\documentclass{article}
\pdfoutput=1
\usepackage{fullpage}
\usepackage[breaklinks,hidelinks]{hyperref}
\hypersetup{
  pdftitle={Strict Rule-Implication over Grounded Arithmetic},
  pdfauthor={Bryan Ford}}

\usepackage{amsmath}
\usepackage{amssymb}
\usepackage{amsthm}
\usepackage{booktabs}
\usepackage{array}
\usepackage{longtable}
\usepackage{tabularx}
\usepackage{float}
\usepackage{multicol}
\usepackage{tikz}
\usetikzlibrary{arrows.meta,positioning}

\usepackage{times}
\usepackage{xspace}
\usepackage{cite}		%
\usepackage{bussproofs}
\usepackage{stmaryrd}
\usepackage[noabbrev,capitalize]{cleveref}
\usepackage{thmtools}
\usepackage{xstring}
\usepackage{graphicx}
\usepackage{subcaption}
\usepackage{nicematrix}		%
\usepackage{longtable}
\usepackage{pifont}

\usepackage{isabelle}
\usepackage{isabellesym}
\usepackage{pdfpages}
\usepackage{ragged2e}
\newcommand{\SNIPTEXT}[1]{#1} %
\newcommand{\SNIP}[2]{\expandafter\newcommand\csname snippet--#1\endcsname{#2}}
\IfFileExists{snips.tex}{\SNIP{SIGA-Paper-Statements:theory:SIGA-Paper-Statements-0}{%
\isakeywordONE{theory}\isamarkupfalse%
\ SIGA{\isacharunderscore}{\kern0pt}Paper{\isacharunderscore}{\kern0pt}Statements\isanewline%
}%
\SNIP{SIGA-Paper-Statements:theory:SIGA-Paper-Statements-1}{%
\ \ \isakeywordTWO{imports}\isanewline%
}%
\SNIP{SIGA-Paper-Statements:theory:SIGA-Paper-Statements-2}{%
\ \ \ \ {\isachardoublequoteopen}RGA{\isacharunderscore}{\kern0pt}SRI{\isachardot}{\kern0pt}RK{\isacharunderscore}{\kern0pt}Ord{\isachardoublequoteclose}\ {\isachardoublequoteopen}RGA{\isacharunderscore}{\kern0pt}SRI{\isachardot}{\kern0pt}RK{\isacharunderscore}{\kern0pt}Gd{\isachardoublequoteclose}\ {\isachardoublequoteopen}RGA{\isacharunderscore}{\kern0pt}SRI{\isachardot}{\kern0pt}RK{\isacharunderscore}{\kern0pt}Tab{\isachardoublequoteclose}\ {\isachardoublequoteopen}RGA{\isacharunderscore}{\kern0pt}SRI{\isachardot}{\kern0pt}RK{\isacharunderscore}{\kern0pt}Host{\isachardoublequoteclose}\ {\isachardoublequoteopen}RGA{\isacharunderscore}{\kern0pt}SRI{\isachardot}{\kern0pt}RK{\isacharunderscore}{\kern0pt}Eval{\isachardoublequoteclose}\isanewline%
}%
\SNIP{SIGA-Paper-Statements:theory:SIGA-Paper-Statements-3}{%
\ \ \ \ {\isachardoublequoteopen}RGA{\isacharunderscore}{\kern0pt}SRI{\isachardot}{\kern0pt}RK{\isacharunderscore}{\kern0pt}Truth{\isachardoublequoteclose}\ {\isachardoublequoteopen}RGA{\isacharunderscore}{\kern0pt}SRI{\isachardot}{\kern0pt}RK{\isacharunderscore}{\kern0pt}Acc{\isachardoublequoteclose}\ {\isachardoublequoteopen}RGA{\isacharunderscore}{\kern0pt}SRI{\isachardot}{\kern0pt}RK{\isacharunderscore}{\kern0pt}Sound{\isachardoublequoteclose}\ {\isachardoublequoteopen}RGA{\isacharunderscore}{\kern0pt}SRI{\isachardot}{\kern0pt}RK{\isacharunderscore}{\kern0pt}Compl{\isachardoublequoteclose}\ {\isachardoublequoteopen}RGA{\isacharunderscore}{\kern0pt}SRI{\isachardot}{\kern0pt}RK{\isacharunderscore}{\kern0pt}Equiv{\isachardoublequoteclose}\isanewline%
}%
\SNIP{SIGA-Paper-Statements:theory:SIGA-Paper-Statements-4}{%
\ \ \ \ {\isachardoublequoteopen}Ordinal{\isachardot}{\kern0pt}Ordinal{\isacharunderscore}{\kern0pt}Acc{\isachardoublequoteclose}\ {\isachardoublequoteopen}IGA{\isachardot}{\kern0pt}IGA{\isacharunderscore}{\kern0pt}Veblen{\isachardoublequoteclose}\ {\isachardoublequoteopen}IGA{\isachardot}{\kern0pt}IGA{\isacharunderscore}{\kern0pt}Truth{\isachardoublequoteclose}\ {\isachardoublequoteopen}IGA{\isachardot}{\kern0pt}IGA{\isacharunderscore}{\kern0pt}StageOrd{\isachardoublequoteclose}\ {\isachardoublequoteopen}IGA{\isacharunderscore}{\kern0pt}Fold{\isachardot}{\kern0pt}Fold{\isacharunderscore}{\kern0pt}Node{\isachardoublequoteclose}\isanewline%
}%
\SNIP{SIGA-Paper-Statements:theory:SIGA-Paper-Statements-5}{%
\ \ \ \ {\isachardoublequoteopen}RGA{\isacharunderscore}{\kern0pt}Kit{\isachardot}{\kern0pt}Term{\isacharunderscore}{\kern0pt}Coders{\isachardoublequoteclose}\ {\isachardoublequoteopen}IGA{\isacharunderscore}{\kern0pt}Adopt{\isachardot}{\kern0pt}Adopt{\isacharunderscore}{\kern0pt}IGA{\isachardoublequoteclose}\ {\isachardoublequoteopen}IGA{\isacharunderscore}{\kern0pt}Goedel{\isachardot}{\kern0pt}Goedel{\isacharunderscore}{\kern0pt}IGA{\isachardoublequoteclose}\ {\isachardoublequoteopen}SIGA{\isacharunderscore}{\kern0pt}Base{\isachardot}{\kern0pt}SGF{\isacharunderscore}{\kern0pt}Pos{\isachardoublequoteclose}\isanewline%
}%
\SNIP{SIGA-Paper-Statements:theory:SIGA-Paper-Statements-6}{%
\ \ \ \ {\isachardoublequoteopen}SIGA{\isacharunderscore}{\kern0pt}Base{\isachardot}{\kern0pt}SGF{\isacharunderscore}{\kern0pt}Rule{\isachardoublequoteclose}\ {\isachardoublequoteopen}SIGA{\isacharunderscore}{\kern0pt}Base{\isachardot}{\kern0pt}SGF{\isacharunderscore}{\kern0pt}IGA{\isachardoublequoteclose}\ {\isachardoublequoteopen}SIGA{\isacharunderscore}{\kern0pt}Base{\isachardot}{\kern0pt}SGF{\isacharunderscore}{\kern0pt}Sound{\isachardoublequoteclose}\ {\isachardoublequoteopen}SIGA{\isacharunderscore}{\kern0pt}Base{\isachardot}{\kern0pt}SGF{\isacharunderscore}{\kern0pt}Cor{\isachardoublequoteclose}\isanewline%
}%
\SNIP{SIGA-Paper-Statements:theory:SIGA-Paper-Statements-7}{%
\ \ \ \ {\isachardoublequoteopen}SIGA{\isacharunderscore}{\kern0pt}Base{\isachardot}{\kern0pt}SGF{\isacharunderscore}{\kern0pt}Empty{\isachardoublequoteclose}\ {\isachardoublequoteopen}SIGA{\isacharunderscore}{\kern0pt}Veblen{\isachardot}{\kern0pt}SGV{\isacharunderscore}{\kern0pt}Tab{\isachardoublequoteclose}\ {\isachardoublequoteopen}SIGA{\isacharunderscore}{\kern0pt}Veblen{\isachardot}{\kern0pt}SGV{\isacharunderscore}{\kern0pt}Incl{\isachardoublequoteclose}\ {\isachardoublequoteopen}SIGA{\isacharunderscore}{\kern0pt}Veblen{\isachardot}{\kern0pt}SGV{\isacharunderscore}{\kern0pt}Main{\isachardoublequoteclose}\isanewline%
}%
\SNIP{SIGA-Paper-Statements:theory:SIGA-Paper-Statements-8}{%
\ \ \ \ {\isachardoublequoteopen}SIGA{\isacharunderscore}{\kern0pt}Veblen{\isachardot}{\kern0pt}SGV{\isacharunderscore}{\kern0pt}Empty{\isachardoublequoteclose}\ {\isachardoublequoteopen}SIGA{\isacharunderscore}{\kern0pt}BH{\isachardot}{\kern0pt}SGB{\isacharunderscore}{\kern0pt}Tab{\isachardoublequoteclose}\ {\isachardoublequoteopen}SIGA{\isacharunderscore}{\kern0pt}BH{\isachardot}{\kern0pt}SGB{\isacharunderscore}{\kern0pt}Main{\isachardoublequoteclose}\ {\isachardoublequoteopen}SIGA{\isacharunderscore}{\kern0pt}OT{\isachardot}{\kern0pt}SGO{\isacharunderscore}{\kern0pt}Base{\isachardoublequoteclose}\isanewline%
}%
\SNIP{SIGA-Paper-Statements:theory:SIGA-Paper-Statements-9}{%
\ \ \ \ {\isachardoublequoteopen}SIGA{\isacharunderscore}{\kern0pt}OT{\isachardot}{\kern0pt}SGO{\isacharunderscore}{\kern0pt}Loc{\isachardoublequoteclose}\ {\isachardoublequoteopen}SIGA{\isacharunderscore}{\kern0pt}OT{\isachardot}{\kern0pt}SGO{\isacharunderscore}{\kern0pt}Main{\isachardoublequoteclose}\ {\isachardoublequoteopen}GML{\isacharunderscore}{\kern0pt}SRI{\isacharunderscore}{\kern0pt}RE{\isachardot}{\kern0pt}RKR{\isacharunderscore}{\kern0pt}Kit{\isachardoublequoteclose}\ {\isachardoublequoteopen}GML{\isacharunderscore}{\kern0pt}SRI{\isacharunderscore}{\kern0pt}RE{\isachardot}{\kern0pt}RKU{\isacharunderscore}{\kern0pt}Tab{\isachardoublequoteclose}\isanewline%
}%
\SNIP{SIGA-Paper-Statements:theory:SIGA-Paper-Statements-10}{%
\ \ \ \ {\isachardoublequoteopen}SIGA{\isacharunderscore}{\kern0pt}Univ{\isachardot}{\kern0pt}SGU{\isacharunderscore}{\kern0pt}Main{\isachardoublequoteclose}\ {\isachardoublequoteopen}SIGA{\isacharunderscore}{\kern0pt}OT{\isacharunderscore}{\kern0pt}Univ{\isachardot}{\kern0pt}SGU{\isacharunderscore}{\kern0pt}OT{\isachardoublequoteclose}\ {\isachardoublequoteopen}SIGA{\isacharunderscore}{\kern0pt}Levels{\isacharunderscore}{\kern0pt}Fin{\isachardot}{\kern0pt}SGL{\isacharunderscore}{\kern0pt}Tab{\isachardoublequoteclose}\ {\isachardoublequoteopen}SIGA{\isacharunderscore}{\kern0pt}Levels{\isacharunderscore}{\kern0pt}OTQ{\isachardot}{\kern0pt}SGQ{\isacharunderscore}{\kern0pt}Pk{\isachardoublequoteclose}\isanewline%
}%
\SNIP{SIGA-Paper-Statements:theory:SIGA-Paper-Statements-11}{%
\ \ \ \ {\isachardoublequoteopen}SIGA{\isacharunderscore}{\kern0pt}Levels{\isacharunderscore}{\kern0pt}OTQ{\isachardot}{\kern0pt}SGQ{\isacharunderscore}{\kern0pt}Tab{\isachardoublequoteclose}\ {\isachardoublequoteopen}SIGA{\isacharunderscore}{\kern0pt}Levels{\isacharunderscore}{\kern0pt}OTQ{\isachardot}{\kern0pt}SGQ{\isacharunderscore}{\kern0pt}Acc{\isachardoublequoteclose}\ {\isachardoublequoteopen}OTQ{\isacharunderscore}{\kern0pt}Direct{\isachardot}{\kern0pt}OTQ{\isacharunderscore}{\kern0pt}Inst{\isachardoublequoteclose}\ {\isachardoublequoteopen}SIGA{\isacharunderscore}{\kern0pt}Sep{\isachardot}{\kern0pt}SGS{\isacharunderscore}{\kern0pt}Main{\isachardoublequoteclose}\isanewline%
}%
\SNIP{SIGA-Paper-Statements:theory:SIGA-Paper-Statements-12}{%
\ \ \ \ {\isachardoublequoteopen}SIGA{\isacharunderscore}{\kern0pt}Truth{\isachardot}{\kern0pt}C{\isadigit{3}}X{\isacharunderscore}{\kern0pt}Tr{\isachardoublequoteclose}\ {\isachardoublequoteopen}SIGA{\isacharunderscore}{\kern0pt}Truth{\isadigit{0}}{\isachardot}{\kern0pt}SGR{\isacharunderscore}{\kern0pt}H{\isachardoublequoteclose}\ {\isachardoublequoteopen}SIGA{\isacharunderscore}{\kern0pt}Truth{\isadigit{0}}{\isachardot}{\kern0pt}SGR{\isacharunderscore}{\kern0pt}Main{\isachardoublequoteclose}\ {\isachardoublequoteopen}SIGA{\isacharunderscore}{\kern0pt}Truth{\isadigit{0}}{\isachardot}{\kern0pt}SGR{\isacharunderscore}{\kern0pt}Final{\isachardoublequoteclose}\isanewline%
}%
\SNIP{SIGA-Paper-Statements:theory:SIGA-Paper-Statements-13}{%
\ \ \ \ {\isachardoublequoteopen}SIGA{\isacharunderscore}{\kern0pt}Meta{\isachardot}{\kern0pt}SGM{\isacharunderscore}{\kern0pt}PG{\isachardoublequoteclose}\ {\isachardoublequoteopen}SIGA{\isacharunderscore}{\kern0pt}Meta{\isachardot}{\kern0pt}SGM{\isacharunderscore}{\kern0pt}Truths{\isachardoublequoteclose}\ {\isachardoublequoteopen}SIGA{\isacharunderscore}{\kern0pt}Meta{\isachardot}{\kern0pt}SGM{\isacharunderscore}{\kern0pt}Main{\isachardoublequoteclose}\ {\isachardoublequoteopen}SIGA{\isacharunderscore}{\kern0pt}Goedel{\isadigit{2}}{\isachardot}{\kern0pt}HG{\isadigit{2}}{\isacharunderscore}{\kern0pt}Locale{\isachardoublequoteclose}\isanewline%
}%
\SNIP{SIGA-Paper-Statements:theory:SIGA-Paper-Statements-14}{%
\ \ \ \ {\isachardoublequoteopen}SIGA{\isacharunderscore}{\kern0pt}Goedel{\isadigit{2}}{\isachardot}{\kern0pt}HG{\isadigit{2}}{\isacharunderscore}{\kern0pt}Host{\isachardoublequoteclose}\ {\isachardoublequoteopen}SIGA{\isacharunderscore}{\kern0pt}Chk{\isachardot}{\kern0pt}C{\isadigit{3}}X{\isacharunderscore}{\kern0pt}HostGfix{\isachardoublequoteclose}\ {\isachardoublequoteopen}SIGA{\isacharunderscore}{\kern0pt}Family{\isachardot}{\kern0pt}STW{\isacharunderscore}{\kern0pt}Def{\isachardoublequoteclose}\ {\isachardoublequoteopen}SIGA{\isacharunderscore}{\kern0pt}Family{\isachardot}{\kern0pt}STW{\isacharunderscore}{\kern0pt}Step{\isachardoublequoteclose}\isanewline%
}%
\SNIP{SIGA-Paper-Statements:theory:SIGA-Paper-Statements-15}{%
\ \ \ \ {\isachardoublequoteopen}SIGA{\isacharunderscore}{\kern0pt}Family{\isacharunderscore}{\kern0pt}Sep{\isachardot}{\kern0pt}STW{\isacharunderscore}{\kern0pt}Sep{\isachardoublequoteclose}\ {\isachardoublequoteopen}SIGA{\isacharunderscore}{\kern0pt}Leveled{\isacharunderscore}{\kern0pt}Table{\isachardot}{\kern0pt}LVN{\isacharunderscore}{\kern0pt}Kit{\isachardoublequoteclose}\ {\isachardoublequoteopen}SIGA{\isacharunderscore}{\kern0pt}Leveled{\isacharunderscore}{\kern0pt}Table{\isachardot}{\kern0pt}LVN{\isacharunderscore}{\kern0pt}Table{\isachardoublequoteclose}\isanewline%
}%
\SNIP{SIGA-Paper-Statements:theory:SIGA-Paper-Statements-16}{%
\ \ \ \ {\isachardoublequoteopen}SIGA{\isacharunderscore}{\kern0pt}Leveled{\isacharunderscore}{\kern0pt}Table{\isachardot}{\kern0pt}LVN{\isacharunderscore}{\kern0pt}Diag{\isachardoublequoteclose}\ {\isachardoublequoteopen}SIGA{\isacharunderscore}{\kern0pt}Leveled{\isacharunderscore}{\kern0pt}Bound{\isachardot}{\kern0pt}LVL{\isacharunderscore}{\kern0pt}Det{\isachardoublequoteclose}\ {\isachardoublequoteopen}SIGA{\isacharunderscore}{\kern0pt}Leveled{\isacharunderscore}{\kern0pt}Bound{\isachardot}{\kern0pt}LVL{\isacharunderscore}{\kern0pt}L{\isadigit{0}}{\isachardoublequoteclose}\isanewline%
}%
\SNIP{SIGA-Paper-Statements:theory:SIGA-Paper-Statements-17}{%
\ \ \ \ {\isachardoublequoteopen}SIGA{\isacharunderscore}{\kern0pt}Leveled{\isacharunderscore}{\kern0pt}Sep{\isachardot}{\kern0pt}LVS{\isacharunderscore}{\kern0pt}Incl{\isachardoublequoteclose}\ {\isachardoublequoteopen}SIGA{\isacharunderscore}{\kern0pt}Leveled{\isacharunderscore}{\kern0pt}Sep{\isachardot}{\kern0pt}LVS{\isacharunderscore}{\kern0pt}G{\isadigit{2}}{\isachardoublequoteclose}\ {\isachardoublequoteopen}SIGA{\isacharunderscore}{\kern0pt}Leveled{\isacharunderscore}{\kern0pt}Lane{\isachardot}{\kern0pt}LVC{\isacharunderscore}{\kern0pt}Lvl{\isachardoublequoteclose}\isanewline%
}%
\SNIP{SIGA-Paper-Statements:theory:SIGA-Paper-Statements-18}{%
\ \ \ \ {\isachardoublequoteopen}SIGA{\isacharunderscore}{\kern0pt}Leveled{\isacharunderscore}{\kern0pt}Open{\isachardot}{\kern0pt}LVW{\isacharunderscore}{\kern0pt}Code{\isachardoublequoteclose}\ {\isachardoublequoteopen}SIGA{\isacharunderscore}{\kern0pt}Leveled{\isacharunderscore}{\kern0pt}Open{\isachardot}{\kern0pt}LVW{\isacharunderscore}{\kern0pt}Final{\isachardoublequoteclose}\ {\isachardoublequoteopen}SIGA{\isacharunderscore}{\kern0pt}Leveled{\isacharunderscore}{\kern0pt}Open{\isachardot}{\kern0pt}LVW{\isacharunderscore}{\kern0pt}Bnd{\isachardoublequoteclose}\isanewline%
}%
\SNIP{SIGA-Paper-Statements:theory:SIGA-Paper-Statements-19}{%
\ \ \ \ {\isachardoublequoteopen}SIGA{\isacharunderscore}{\kern0pt}Decided{\isachardot}{\kern0pt}SDT{\isacharunderscore}{\kern0pt}Rules{\isachardoublequoteclose}\ {\isachardoublequoteopen}SIGA{\isacharunderscore}{\kern0pt}Decided{\isachardot}{\kern0pt}SDT{\isacharunderscore}{\kern0pt}Tr{\isachardoublequoteclose}\ {\isachardoublequoteopen}SIGA{\isacharunderscore}{\kern0pt}Decided{\isachardot}{\kern0pt}SDT{\isacharunderscore}{\kern0pt}Fix{\isachardoublequoteclose}\ {\isachardoublequoteopen}SIGA{\isacharunderscore}{\kern0pt}Decided{\isachardot}{\kern0pt}SDT{\isacharunderscore}{\kern0pt}Veblen{\isachardoublequoteclose}\isanewline%
}%
\SNIP{SIGA-Paper-Statements:theory:SIGA-Paper-Statements-20}{%
\ \ \ \ {\isachardoublequoteopen}SIGA{\isacharunderscore}{\kern0pt}Decided{\isachardot}{\kern0pt}SDT{\isacharunderscore}{\kern0pt}Sep{\isachardoublequoteclose}\ {\isachardoublequoteopen}SIGA{\isacharunderscore}{\kern0pt}Decided{\isachardot}{\kern0pt}SDT{\isacharunderscore}{\kern0pt}SepC{\isadigit{3}}{\isachardoublequoteclose}\ {\isachardoublequoteopen}SIGA{\isacharunderscore}{\kern0pt}Table{\isachardot}{\kern0pt}SC{\isacharunderscore}{\kern0pt}Pkg{\isachardoublequoteclose}\ {\isachardoublequoteopen}SIGA{\isacharunderscore}{\kern0pt}Table{\isachardot}{\kern0pt}SC{\isacharunderscore}{\kern0pt}Tab{\isachardoublequoteclose}\isanewline%
}%
\SNIP{SIGA-Paper-Statements:theory:SIGA-Paper-Statements-21}{%
\ \ \ \ {\isachardoublequoteopen}SIGA{\isacharunderscore}{\kern0pt}Table{\isachardot}{\kern0pt}SC{\isacharunderscore}{\kern0pt}Univ{\isachardoublequoteclose}\ {\isachardoublequoteopen}SIGA{\isacharunderscore}{\kern0pt}Table{\isacharunderscore}{\kern0pt}Levels{\isachardot}{\kern0pt}SCL{\isacharunderscore}{\kern0pt}More{\isachardoublequoteclose}\ {\isachardoublequoteopen}SIGA{\isacharunderscore}{\kern0pt}Table{\isacharunderscore}{\kern0pt}Levels{\isachardot}{\kern0pt}SCL{\isacharunderscore}{\kern0pt}Inst{\isachardoublequoteclose}\isanewline%
}%
\SNIP{SIGA-Paper-Statements:theory:SIGA-Paper-Statements-22}{%
\ \ \ \ {\isachardoublequoteopen}SIGA{\isacharunderscore}{\kern0pt}Table{\isacharunderscore}{\kern0pt}Truth{\isadigit{0}}{\isachardot}{\kern0pt}SCC{\isacharunderscore}{\kern0pt}Inst{\isachardoublequoteclose}\ {\isachardoublequoteopen}SIGA{\isacharunderscore}{\kern0pt}Table{\isacharunderscore}{\kern0pt}Own{\isachardot}{\kern0pt}SCQ{\isacharunderscore}{\kern0pt}Own{\isachardoublequoteclose}\ {\isachardoublequoteopen}SIGA{\isacharunderscore}{\kern0pt}Table{\isacharunderscore}{\kern0pt}RE{\isachardot}{\kern0pt}SCD{\isacharunderscore}{\kern0pt}Inst{\isachardoublequoteclose}\isanewline%
}%
\SNIP{SIGA-Paper-Statements:theory:SIGA-Paper-Statements-23}{%
\ \ \ \ {\isachardoublequoteopen}SIGA{\isacharunderscore}{\kern0pt}B{\isadigit{8}}{\isadigit{7}}{\isachardot}{\kern0pt}SGC{\isacharunderscore}{\kern0pt}B{\isadigit{8}}{\isadigit{7}}{\isacharunderscore}{\kern0pt}Lit{\isachardoublequoteclose}\ {\isachardoublequoteopen}SIGA{\isacharunderscore}{\kern0pt}Upper{\isacharunderscore}{\kern0pt}RE{\isachardot}{\kern0pt}RKO{\isacharunderscore}{\kern0pt}FinRE{\isachardoublequoteclose}\ {\isachardoublequoteopen}SIGA{\isacharunderscore}{\kern0pt}Truth{\isacharunderscore}{\kern0pt}Det{\isachardot}{\kern0pt}C{\isadigit{3}}XK{\isacharunderscore}{\kern0pt}Closure{\isachardoublequoteclose}\isanewline%
}%
\SNIP{SIGA-Paper-Statements:theory:SIGA-Paper-Statements-24}{%
\ \ \ \ {\isachardoublequoteopen}SIGA{\isacharunderscore}{\kern0pt}Truth{\isacharunderscore}{\kern0pt}Excl{\isachardot}{\kern0pt}C{\isadigit{3}}XE{\isacharunderscore}{\kern0pt}Closure{\isachardoublequoteclose}\ {\isachardoublequoteopen}SIGA{\isacharunderscore}{\kern0pt}Truth{\isacharunderscore}{\kern0pt}Head{\isachardot}{\kern0pt}C{\isadigit{3}}XH{\isacharunderscore}{\kern0pt}FwdC{\isachardoublequoteclose}\ {\isachardoublequoteopen}SIGA{\isacharunderscore}{\kern0pt}Truth{\isacharunderscore}{\kern0pt}Head{\isachardot}{\kern0pt}C{\isadigit{3}}XH{\isacharunderscore}{\kern0pt}BwdC{\isachardoublequoteclose}\isanewline%
}%
\SNIP{SIGA-Paper-Statements:theory:SIGA-Paper-Statements-25}{%
\ \ \ \ {\isachardoublequoteopen}SIGA{\isacharunderscore}{\kern0pt}Truth{\isacharunderscore}{\kern0pt}Laws{\isachardot}{\kern0pt}C{\isadigit{3}}XA{\isacharunderscore}{\kern0pt}List{\isachardoublequoteclose}\ {\isachardoublequoteopen}SIGA{\isacharunderscore}{\kern0pt}Fold{\isachardot}{\kern0pt}C{\isadigit{3}}XJR{\isacharunderscore}{\kern0pt}Fold{\isachardoublequoteclose}\ {\isachardoublequoteopen}SIGA{\isacharunderscore}{\kern0pt}Guarded{\isachardot}{\kern0pt}C{\isadigit{3}}XV{\isacharunderscore}{\kern0pt}Cons{\isachardoublequoteclose}\isanewline%
}%
\SNIP{SIGA-Paper-Statements:theory:SIGA-Paper-Statements-26}{%
\ \ \ \ {\isachardoublequoteopen}IGA{\isacharunderscore}{\kern0pt}OT{\isacharunderscore}{\kern0pt}Bridge{\isachardot}{\kern0pt}OTW{\isacharunderscore}{\kern0pt}Bridge{\isachardoublequoteclose}\ {\isachardoublequoteopen}SIGA{\isacharunderscore}{\kern0pt}Calib{\isachardot}{\kern0pt}SGC{\isacharunderscore}{\kern0pt}Gentzen{\isachardoublequoteclose}\ {\isachardoublequoteopen}SIGA{\isacharunderscore}{\kern0pt}Sep{\isacharunderscore}{\kern0pt}Own{\isachardot}{\kern0pt}SGSQ{\isacharunderscore}{\kern0pt}Main{\isachardoublequoteclose}\isanewline%
}%
\SNIP{SIGA-Paper-Statements:theory:SIGA-Paper-Statements-27}{%
\ \ \ \ {\isachardoublequoteopen}SIGA{\isacharunderscore}{\kern0pt}Sep{\isacharunderscore}{\kern0pt}Own{\isadigit{2}}{\isachardot}{\kern0pt}SGSQ{\isadigit{2}}{\isacharunderscore}{\kern0pt}Main{\isachardoublequoteclose}\ {\isachardoublequoteopen}SIGA{\isacharunderscore}{\kern0pt}B{\isadigit{8}}{\isadigit{7}}W{\isachardot}{\kern0pt}B{\isadigit{8}}{\isadigit{7}}W{\isacharunderscore}{\kern0pt}Host{\isachardoublequoteclose}\ {\isachardoublequoteopen}SIGA{\isacharunderscore}{\kern0pt}B{\isadigit{8}}{\isadigit{7}}{\isacharunderscore}{\kern0pt}Union{\isachardot}{\kern0pt}SGC{\isacharunderscore}{\kern0pt}Uni{\isacharunderscore}{\kern0pt}Tab{\isachardoublequoteclose}\isanewline%
}%
\SNIP{SIGA-Paper-Statements:theory:SIGA-Paper-Statements-28}{%
\ \ \ \ {\isachardoublequoteopen}SIGA{\isacharunderscore}{\kern0pt}B{\isadigit{8}}{\isadigit{7}}W{\isacharunderscore}{\kern0pt}Gen{\isachardot}{\kern0pt}BWG{\isacharunderscore}{\kern0pt}Host{\isachardoublequoteclose}\ {\isachardoublequoteopen}SIGA{\isacharunderscore}{\kern0pt}B{\isadigit{8}}{\isadigit{7}}W{\isacharunderscore}{\kern0pt}Gen{\isachardot}{\kern0pt}BWG{\isacharunderscore}{\kern0pt}Read{\isachardoublequoteclose}\ {\isachardoublequoteopen}SIGA{\isacharunderscore}{\kern0pt}B{\isadigit{8}}{\isadigit{7}}W{\isacharunderscore}{\kern0pt}Gen{\isachardot}{\kern0pt}BWG{\isacharunderscore}{\kern0pt}Tree{\isachardoublequoteclose}\isanewline%
}%
\SNIP{SIGA-Paper-Statements:theory:SIGA-Paper-Statements-29}{%
\ \ \ \ {\isachardoublequoteopen}SIGA{\isacharunderscore}{\kern0pt}B{\isadigit{8}}{\isadigit{7}}W{\isacharunderscore}{\kern0pt}Gen{\isachardot}{\kern0pt}BWG{\isacharunderscore}{\kern0pt}Lit{\isachardoublequoteclose}\ {\isachardoublequoteopen}SIGA{\isacharunderscore}{\kern0pt}B{\isadigit{8}}{\isadigit{7}}W{\isacharunderscore}{\kern0pt}Term{\isachardot}{\kern0pt}BWT{\isacharunderscore}{\kern0pt}Term{\isachardoublequoteclose}\ {\isachardoublequoteopen}SIGA{\isacharunderscore}{\kern0pt}Decided{\isacharunderscore}{\kern0pt}Eq{\isachardot}{\kern0pt}SDQ{\isacharunderscore}{\kern0pt}Eq{\isachardoublequoteclose}\isanewline%
}%
\SNIP{SIGA-Paper-Statements:theory:SIGA-Paper-Statements-30}{%
\ \ \ \ {\isachardoublequoteopen}SIGA{\isacharunderscore}{\kern0pt}Decided{\isacharunderscore}{\kern0pt}Sat{\isachardot}{\kern0pt}SDS{\isacharunderscore}{\kern0pt}Into{\isachardoublequoteclose}\ {\isachardoublequoteopen}SIGA{\isacharunderscore}{\kern0pt}Decided{\isacharunderscore}{\kern0pt}Sat{\isachardot}{\kern0pt}SDS{\isacharunderscore}{\kern0pt}Loc{\isachardoublequoteclose}\ {\isachardoublequoteopen}SIGA{\isacharunderscore}{\kern0pt}Decided{\isacharunderscore}{\kern0pt}Sat{\isachardot}{\kern0pt}SDS{\isacharunderscore}{\kern0pt}Full{\isachardoublequoteclose}\isanewline%
}%
\SNIP{SIGA-Paper-Statements:theory:SIGA-Paper-Statements-31}{%
\ \ \ \ {\isachardoublequoteopen}SIGA{\isacharunderscore}{\kern0pt}Decided{\isacharunderscore}{\kern0pt}Sat{\isachardot}{\kern0pt}SDS{\isacharunderscore}{\kern0pt}Ctl{\isachardoublequoteclose}\ {\isachardoublequoteopen}SIGA{\isacharunderscore}{\kern0pt}Leveled{\isacharunderscore}{\kern0pt}Bd{\isachardot}{\kern0pt}LVBD{\isacharunderscore}{\kern0pt}Main{\isachardoublequoteclose}\ {\isachardoublequoteopen}SIGA{\isacharunderscore}{\kern0pt}Ctl{\isachardot}{\kern0pt}SCT{\isacharunderscore}{\kern0pt}Ctl{\isachardoublequoteclose}\ {\isachardoublequoteopen}SIGA{\isacharunderscore}{\kern0pt}Ctl{\isachardot}{\kern0pt}SCA{\isacharunderscore}{\kern0pt}Ctl{\isachardoublequoteclose}\isanewline%
}%
\SNIP{SIGA-Paper-Statements:theory:SIGA-Paper-Statements-32}{%
\ \ \ \ {\isachardoublequoteopen}SIGA{\isacharunderscore}{\kern0pt}UserKit{\isachardot}{\kern0pt}SUK{\isacharunderscore}{\kern0pt}Example{\isachardoublequoteclose}\ {\isachardoublequoteopen}IGA{\isacharunderscore}{\kern0pt}Veblen{\isacharunderscore}{\kern0pt}PCNF{\isachardot}{\kern0pt}VPC{\isacharunderscore}{\kern0pt}Bridge{\isachardoublequoteclose}\ {\isachardoublequoteopen}RGA{\isacharunderscore}{\kern0pt}SRI{\isachardot}{\kern0pt}RK{\isacharunderscore}{\kern0pt}Rules{\isachardoublequoteclose}\ {\isachardoublequoteopen}RGA{\isacharunderscore}{\kern0pt}SRI{\isachardot}{\kern0pt}RK{\isacharunderscore}{\kern0pt}Level{\isachardoublequoteclose}\isanewline%
}%
\SNIP{SIGA-Paper-Statements:theory:SIGA-Paper-Statements-33}{%
\ \ \ \ {\isachardoublequoteopen}SIGA{\isacharunderscore}{\kern0pt}Base{\isachardot}{\kern0pt}SGF{\isacharunderscore}{\kern0pt}Inst{\isachardoublequoteclose}\ {\isachardoublequoteopen}SIGA{\isacharunderscore}{\kern0pt}Veblen{\isachardot}{\kern0pt}SGV{\isacharunderscore}{\kern0pt}Lgen{\isachardoublequoteclose}\ {\isachardoublequoteopen}SIGA{\isacharunderscore}{\kern0pt}Veblen{\isachardot}{\kern0pt}SGV{\isacharunderscore}{\kern0pt}Cor{\isachardoublequoteclose}\ {\isachardoublequoteopen}SIGA{\isacharunderscore}{\kern0pt}B{\isadigit{8}}{\isadigit{7}}W{\isachardot}{\kern0pt}B{\isadigit{8}}{\isadigit{7}}W{\isacharunderscore}{\kern0pt}Seq{\isachardoublequoteclose}\isanewline%
}%
\SNIP{SIGA-Paper-Statements:theory:SIGA-Paper-Statements-34}{%
\ \ \ \ {\isachardoublequoteopen}SIGA{\isacharunderscore}{\kern0pt}Decided{\isachardot}{\kern0pt}SDT{\isacharunderscore}{\kern0pt}Embed{\isachardoublequoteclose}\ {\isachardoublequoteopen}SIGA{\isacharunderscore}{\kern0pt}Decided{\isachardot}{\kern0pt}SDT{\isacharunderscore}{\kern0pt}Inst{\isachardoublequoteclose}\ {\isachardoublequoteopen}SIGA{\isacharunderscore}{\kern0pt}Table{\isacharunderscore}{\kern0pt}RE{\isachardot}{\kern0pt}SCD{\isacharunderscore}{\kern0pt}Good{\isachardoublequoteclose}\ {\isachardoublequoteopen}IGA{\isachardot}{\kern0pt}IGA{\isacharunderscore}{\kern0pt}Ordinal{\isachardoublequoteclose}\isanewline%
}%
\SNIP{SIGA-Paper-Statements:theory:SIGA-Paper-Statements-35}{%
\ \ \ \ {\isachardoublequoteopen}IGA{\isacharunderscore}{\kern0pt}OT{\isacharunderscore}{\kern0pt}Kit{\isachardot}{\kern0pt}OT{\isacharunderscore}{\kern0pt}Notation{\isachardoublequoteclose}\ {\isachardoublequoteopen}IGA{\isacharunderscore}{\kern0pt}OT{\isacharunderscore}{\kern0pt}Bridge{\isachardot}{\kern0pt}OTW{\isacharunderscore}{\kern0pt}Cite{\isachardoublequoteclose}\ {\isachardoublequoteopen}ONO{\isachardot}{\kern0pt}ONO{\isacharunderscore}{\kern0pt}Jump{\isacharunderscore}{\kern0pt}Meta{\isachardoublequoteclose}\isanewline%
}%
\SNIP{SIGA-Paper-Statements:theory:SIGA-Paper-Statements-36}{%
\ \ \ \ {\isachardoublequoteopen}IGA{\isacharunderscore}{\kern0pt}ConPA{\isacharunderscore}{\kern0pt}Checker{\isachardot}{\kern0pt}GChk{\isacharunderscore}{\kern0pt}Faith{\isachardoublequoteclose}\ {\isachardoublequoteopen}IGA{\isacharunderscore}{\kern0pt}Univ{\isachardot}{\kern0pt}UV{\isacharunderscore}{\kern0pt}Obstr{\isachardoublequoteclose}\ {\isachardoublequoteopen}SIGA{\isacharunderscore}{\kern0pt}Calib{\isachardot}{\kern0pt}SGC{\isacharunderscore}{\kern0pt}B{\isadigit{8}}{\isadigit{7}}{\isachardoublequoteclose}\ {\isachardoublequoteopen}SIGA{\isacharunderscore}{\kern0pt}Ctl{\isachardot}{\kern0pt}SCS{\isacharunderscore}{\kern0pt}Ctl{\isachardoublequoteclose}\isanewline%
}%
\SNIP{SIGA-Paper-Statements:theory:SIGA-Paper-Statements-37}{%
\ \ \ \ {\isachardoublequoteopen}SIGA{\isacharunderscore}{\kern0pt}Family{\isacharunderscore}{\kern0pt}Union{\isachardot}{\kern0pt}STU{\isacharunderscore}{\kern0pt}Union{\isachardoublequoteclose}\ {\isachardoublequoteopen}SIGA{\isacharunderscore}{\kern0pt}Ctl{\isacharunderscore}{\kern0pt}Strat{\isachardot}{\kern0pt}SGST{\isacharunderscore}{\kern0pt}Ctl{\isachardoublequoteclose}\ {\isachardoublequoteopen}IGA{\isacharunderscore}{\kern0pt}ConPA{\isacharunderscore}{\kern0pt}Main{\isachardot}{\kern0pt}ConPA{\isacharunderscore}{\kern0pt}Main{\isachardoublequoteclose}\isanewline%
}%
\SNIP{SIGA-Paper-Statements:theory:SIGA-Paper-Statements-38}{%
\ \ \ \ {\isachardoublequoteopen}RGA{\isachardot}{\kern0pt}RGA{\isacharunderscore}{\kern0pt}SystemT{\isacharunderscore}{\kern0pt}PR{\isachardoublequoteclose}\ {\isachardoublequoteopen}RGA{\isacharunderscore}{\kern0pt}Kit{\isachardot}{\kern0pt}Code{\isacharunderscore}{\kern0pt}Reader{\isachardoublequoteclose}\ {\isachardoublequoteopen}SIGA{\isacharunderscore}{\kern0pt}Ctl{\isacharunderscore}{\kern0pt}Strat{\isachardot}{\kern0pt}SGSI{\isacharunderscore}{\kern0pt}Ctl{\isachardoublequoteclose}\ {\isachardoublequoteopen}G{\isadigit{2}}{\isacharunderscore}{\kern0pt}Locale{\isachardot}{\kern0pt}G{\isadigit{2}}{\isacharunderscore}{\kern0pt}Locale{\isachardoublequoteclose}\isanewline%
}%
\SNIP{SIGA-Paper-Statements:theory:SIGA-Paper-Statements-39}{%
\ \ \ \ {\isachardoublequoteopen}GCalc{\isacharunderscore}{\kern0pt}Core{\isachardot}{\kern0pt}GCalc{\isacharunderscore}{\kern0pt}Core{\isachardoublequoteclose}\ {\isachardoublequoteopen}IGA{\isacharunderscore}{\kern0pt}Checker{\isachardot}{\kern0pt}Chk{\isacharunderscore}{\kern0pt}IGA{\isacharunderscore}{\kern0pt}Table{\isachardoublequoteclose}\ {\isachardoublequoteopen}IGA{\isacharunderscore}{\kern0pt}Fold{\isacharunderscore}{\kern0pt}Con{\isachardot}{\kern0pt}FC{\isacharunderscore}{\kern0pt}WfTbl{\isachardoublequoteclose}\isanewline%
}%
\SNIP{SIGA-Paper-Statements:theory:SIGA-Paper-Statements-40}{%
\ \ \ \ {\isachardoublequoteopen}IGA{\isacharunderscore}{\kern0pt}Gentzen{\isachardot}{\kern0pt}Gentzen{\isacharunderscore}{\kern0pt}Abs{\isachardoublequoteclose}\ {\isachardoublequoteopen}IGA{\isacharunderscore}{\kern0pt}Goedel{\isachardot}{\kern0pt}Goedel{\isacharunderscore}{\kern0pt}Gen{\isacharunderscore}{\kern0pt}Transformers{\isachardoublequoteclose}\ {\isachardoublequoteopen}IGA{\isacharunderscore}{\kern0pt}OT{\isacharunderscore}{\kern0pt}Kit{\isachardot}{\kern0pt}OT{\isacharunderscore}{\kern0pt}Terms{\isachardoublequoteclose}\isanewline%
}%
\SNIP{SIGA-Paper-Statements:theory:SIGA-Paper-Statements-41}{%
\ \ \ \ {\isachardoublequoteopen}IGA{\isacharunderscore}{\kern0pt}PGSem{\isachardot}{\kern0pt}ATI{\isacharunderscore}{\kern0pt}NoCert{\isachardoublequoteclose}\ {\isachardoublequoteopen}IGA{\isachardot}{\kern0pt}IGA{\isacharunderscore}{\kern0pt}BH{\isacharunderscore}{\kern0pt}Acc{\isachardoublequoteclose}\ {\isachardoublequoteopen}IGA{\isachardot}{\kern0pt}IGA{\isacharunderscore}{\kern0pt}StageSound{\isachardoublequoteclose}\ {\isachardoublequoteopen}OIGA{\isachardot}{\kern0pt}GCalc{\isachardoublequoteclose}\ {\isachardoublequoteopen}OIGA{\isachardot}{\kern0pt}GVeblen{\isachardoublequoteclose}\isanewline%
}%
\SNIP{SIGA-Paper-Statements:theory:SIGA-Paper-Statements-42}{%
\ \ \ \ {\isachardoublequoteopen}RGA{\isacharunderscore}{\kern0pt}SRI{\isachardot}{\kern0pt}RK{\isacharunderscore}{\kern0pt}Bridge{\isachardoublequoteclose}\ {\isachardoublequoteopen}RGA{\isacharunderscore}{\kern0pt}SRI{\isachardot}{\kern0pt}RK{\isacharunderscore}{\kern0pt}CertOnly{\isachardoublequoteclose}\ {\isachardoublequoteopen}RGA{\isacharunderscore}{\kern0pt}SRI{\isachardot}{\kern0pt}RK{\isacharunderscore}{\kern0pt}Check{\isachardoublequoteclose}\ {\isachardoublequoteopen}SIGA{\isacharunderscore}{\kern0pt}B{\isadigit{8}}{\isadigit{7}}{\isachardot}{\kern0pt}SGC{\isacharunderscore}{\kern0pt}B{\isadigit{8}}{\isadigit{7}}{\isacharunderscore}{\kern0pt}Uni{\isachardoublequoteclose}\isanewline%
}%
\SNIP{SIGA-Paper-Statements:theory:SIGA-Paper-Statements-43}{%
\ \ \ \ {\isachardoublequoteopen}SIGA{\isacharunderscore}{\kern0pt}BH{\isacharunderscore}{\kern0pt}Univ{\isachardot}{\kern0pt}SGB{\isacharunderscore}{\kern0pt}Univ{\isachardoublequoteclose}\ {\isachardoublequoteopen}SIGA{\isacharunderscore}{\kern0pt}BH{\isachardot}{\kern0pt}SGB{\isacharunderscore}{\kern0pt}Kit{\isachardoublequoteclose}\ {\isachardoublequoteopen}SIGA{\isacharunderscore}{\kern0pt}Chk{\isachardot}{\kern0pt}C{\isadigit{3}}X{\isacharunderscore}{\kern0pt}Chk{\isachardoublequoteclose}\ {\isachardoublequoteopen}SIGA{\isacharunderscore}{\kern0pt}Chk{\isachardot}{\kern0pt}C{\isadigit{3}}X{\isacharunderscore}{\kern0pt}HostClose{\isachardoublequoteclose}\isanewline%
}%
\SNIP{SIGA-Paper-Statements:theory:SIGA-Paper-Statements-44}{%
\ \ \ \ {\isachardoublequoteopen}SIGA{\isacharunderscore}{\kern0pt}Chk{\isachardot}{\kern0pt}C{\isadigit{3}}X{\isacharunderscore}{\kern0pt}HostList{\isachardoublequoteclose}\ {\isachardoublequoteopen}SIGA{\isacharunderscore}{\kern0pt}Ctl{\isachardot}{\kern0pt}SCA{\isacharunderscore}{\kern0pt}Arith{\isachardoublequoteclose}\ {\isachardoublequoteopen}SIGA{\isacharunderscore}{\kern0pt}Ctl{\isachardot}{\kern0pt}SCA{\isacharunderscore}{\kern0pt}Ord{\isachardoublequoteclose}\ {\isachardoublequoteopen}SIGA{\isacharunderscore}{\kern0pt}Ctl{\isachardot}{\kern0pt}SCA{\isacharunderscore}{\kern0pt}Yablo{\isachardoublequoteclose}\isanewline%
}%
\SNIP{SIGA-Paper-Statements:theory:SIGA-Paper-Statements-45}{%
\ \ \ \ {\isachardoublequoteopen}SIGA{\isacharunderscore}{\kern0pt}Decided{\isacharunderscore}{\kern0pt}Sat{\isachardot}{\kern0pt}SDS{\isacharunderscore}{\kern0pt}Kit{\isachardoublequoteclose}\ {\isachardoublequoteopen}SIGA{\isacharunderscore}{\kern0pt}Decided{\isachardot}{\kern0pt}SDT{\isacharunderscore}{\kern0pt}Into{\isachardoublequoteclose}\ {\isachardoublequoteopen}SIGA{\isacharunderscore}{\kern0pt}Detectors{\isachardot}{\kern0pt}HRL{\isacharunderscore}{\kern0pt}Gfix{\isachardoublequoteclose}\isanewline%
}%
\SNIP{SIGA-Paper-Statements:theory:SIGA-Paper-Statements-46}{%
\ \ \ \ {\isachardoublequoteopen}SIGA{\isacharunderscore}{\kern0pt}Detectors{\isachardot}{\kern0pt}HRL{\isacharunderscore}{\kern0pt}List{\isachardoublequoteclose}\ {\isachardoublequoteopen}SIGA{\isacharunderscore}{\kern0pt}Family{\isachardot}{\kern0pt}STW{\isacharunderscore}{\kern0pt}Spec{\isachardoublequoteclose}\ {\isachardoublequoteopen}SIGA{\isacharunderscore}{\kern0pt}Family{\isachardot}{\kern0pt}STW{\isacharunderscore}{\kern0pt}StageA{\isachardoublequoteclose}\isanewline%
}%
\SNIP{SIGA-Paper-Statements:theory:SIGA-Paper-Statements-47}{%
\ \ \ \ {\isachardoublequoteopen}SIGA{\isacharunderscore}{\kern0pt}Family{\isachardot}{\kern0pt}STW{\isacharunderscore}{\kern0pt}Table{\isachardoublequoteclose}\ {\isachardoublequoteopen}SIGA{\isacharunderscore}{\kern0pt}Fold{\isacharunderscore}{\kern0pt}HostArms{\isachardot}{\kern0pt}C{\isadigit{3}}XJS{\isacharunderscore}{\kern0pt}Coll{\isachardoublequoteclose}\ {\isachardoublequoteopen}SIGA{\isacharunderscore}{\kern0pt}Fold{\isacharunderscore}{\kern0pt}Ri{\isachardot}{\kern0pt}C{\isadigit{3}}XJN{\isacharunderscore}{\kern0pt}Ri{\isachardoublequoteclose}\isanewline%
}%
\SNIP{SIGA-Paper-Statements:theory:SIGA-Paper-Statements-48}{%
\ \ \ \ {\isachardoublequoteopen}SIGA{\isacharunderscore}{\kern0pt}Fold{\isacharunderscore}{\kern0pt}Special{\isachardot}{\kern0pt}C{\isadigit{3}}XJL{\isacharunderscore}{\kern0pt}Inst{\isachardoublequoteclose}\ {\isachardoublequoteopen}SIGA{\isacharunderscore}{\kern0pt}Guarded{\isachardot}{\kern0pt}C{\isadigit{3}}XV{\isacharunderscore}{\kern0pt}Reg{\isachardoublequoteclose}\ {\isachardoublequoteopen}SIGA{\isacharunderscore}{\kern0pt}Leveled{\isacharunderscore}{\kern0pt}Open{\isachardot}{\kern0pt}LVW{\isacharunderscore}{\kern0pt}Main{\isachardoublequoteclose}\isanewline%
}%
\SNIP{SIGA-Paper-Statements:theory:SIGA-Paper-Statements-49}{%
\ \ \ \ {\isachardoublequoteopen}SIGA{\isacharunderscore}{\kern0pt}Leveled{\isacharunderscore}{\kern0pt}Open{\isachardot}{\kern0pt}LVW{\isacharunderscore}{\kern0pt}Regress{\isachardoublequoteclose}\ {\isachardoublequoteopen}SIGA{\isacharunderscore}{\kern0pt}Leveled{\isacharunderscore}{\kern0pt}Sep{\isachardot}{\kern0pt}LVS{\isacharunderscore}{\kern0pt}IN{\isachardoublequoteclose}\ {\isachardoublequoteopen}SIGA{\isacharunderscore}{\kern0pt}Levels{\isacharunderscore}{\kern0pt}Fin{\isachardot}{\kern0pt}SGL{\isacharunderscore}{\kern0pt}W{\isachardoublequoteclose}\isanewline%
}%
\SNIP{SIGA-Paper-Statements:theory:SIGA-Paper-Statements-50}{%
\ \ \ \ {\isachardoublequoteopen}SIGA{\isacharunderscore}{\kern0pt}Levels{\isacharunderscore}{\kern0pt}OTQ{\isachardot}{\kern0pt}SGQ{\isacharunderscore}{\kern0pt}Fin{\isachardoublequoteclose}\ {\isachardoublequoteopen}SIGA{\isacharunderscore}{\kern0pt}Meta{\isachardot}{\kern0pt}SGM{\isacharunderscore}{\kern0pt}Det{\isachardoublequoteclose}\ {\isachardoublequoteopen}SIGA{\isacharunderscore}{\kern0pt}Meta{\isachardot}{\kern0pt}SGM{\isacharunderscore}{\kern0pt}Gen{\isachardoublequoteclose}\ {\isachardoublequoteopen}SIGA{\isacharunderscore}{\kern0pt}OT{\isachardot}{\kern0pt}SGO{\isacharunderscore}{\kern0pt}Kit{\isachardoublequoteclose}\isanewline%
}%
\SNIP{SIGA-Paper-Statements:theory:SIGA-Paper-Statements-51}{%
\ \ \ \ {\isachardoublequoteopen}SIGA{\isacharunderscore}{\kern0pt}Sep{\isachardot}{\kern0pt}SGS{\isacharunderscore}{\kern0pt}Emb{\isachardoublequoteclose}\ {\isachardoublequoteopen}SIGA{\isacharunderscore}{\kern0pt}Table{\isacharunderscore}{\kern0pt}Levels{\isachardot}{\kern0pt}SCL{\isacharunderscore}{\kern0pt}Kit{\isachardoublequoteclose}\ {\isachardoublequoteopen}SIGA{\isacharunderscore}{\kern0pt}Table{\isachardot}{\kern0pt}SC{\isacharunderscore}{\kern0pt}Hard{\isachardoublequoteclose}\ {\isachardoublequoteopen}SIGA{\isacharunderscore}{\kern0pt}Table{\isachardot}{\kern0pt}SC{\isacharunderscore}{\kern0pt}Mor{\isachardoublequoteclose}\isanewline%
}%
\SNIP{SIGA-Paper-Statements:theory:SIGA-Paper-Statements-52}{%
\ \ \ \ {\isachardoublequoteopen}SIGA{\isacharunderscore}{\kern0pt}Table{\isachardot}{\kern0pt}SC{\isacharunderscore}{\kern0pt}Tmpl{\isachardoublequoteclose}\ {\isachardoublequoteopen}SIGA{\isacharunderscore}{\kern0pt}Truth{\isacharunderscore}{\kern0pt}Pair{\isachardot}{\kern0pt}C{\isadigit{3}}XP{\isacharunderscore}{\kern0pt}Pair{\isachardoublequoteclose}\ {\isachardoublequoteopen}SIGA{\isacharunderscore}{\kern0pt}Truth{\isachardot}{\kern0pt}C{\isadigit{3}}X{\isacharunderscore}{\kern0pt}Base{\isachardoublequoteclose}\ {\isachardoublequoteopen}SIGA{\isacharunderscore}{\kern0pt}Truth{\isadigit{0}}{\isachardot}{\kern0pt}SGR{\isacharunderscore}{\kern0pt}ArmClo{\isachardoublequoteclose}\isanewline%
}%
\SNIP{SIGA-Paper-Statements:theory:SIGA-Paper-Statements-53}{%
\ \ \ \ {\isachardoublequoteopen}SIGA{\isacharunderscore}{\kern0pt}Truth{\isadigit{0}}{\isachardot}{\kern0pt}SGR{\isacharunderscore}{\kern0pt}ArmG{\isachardoublequoteclose}\ {\isachardoublequoteopen}SIGA{\isacharunderscore}{\kern0pt}Truth{\isadigit{0}}{\isachardot}{\kern0pt}SGR{\isacharunderscore}{\kern0pt}ArmsK{\isachardoublequoteclose}\ {\isachardoublequoteopen}SIGA{\isacharunderscore}{\kern0pt}Truth{\isadigit{0}}{\isachardot}{\kern0pt}SGR{\isacharunderscore}{\kern0pt}ArmsK{\isadigit{3}}{\isachardoublequoteclose}\ {\isachardoublequoteopen}SIGA{\isacharunderscore}{\kern0pt}Truth{\isadigit{0}}{\isachardot}{\kern0pt}SGR{\isacharunderscore}{\kern0pt}Fold{\isachardoublequoteclose}\isanewline%
}%
\SNIP{SIGA-Paper-Statements:theory:SIGA-Paper-Statements-54}{%
\ \ \ \ {\isachardoublequoteopen}SIGA{\isacharunderscore}{\kern0pt}Truth{\isadigit{0}}{\isachardot}{\kern0pt}SGR{\isacharunderscore}{\kern0pt}Frame{\isachardoublequoteclose}\ {\isachardoublequoteopen}SIGA{\isacharunderscore}{\kern0pt}Truth{\isadigit{0}}{\isachardot}{\kern0pt}SGR{\isacharunderscore}{\kern0pt}FrameR{\isachardoublequoteclose}\ {\isachardoublequoteopen}SIGA{\isacharunderscore}{\kern0pt}Truth{\isadigit{0}}{\isachardot}{\kern0pt}SGR{\isacharunderscore}{\kern0pt}Kit{\isachardoublequoteclose}\ {\isachardoublequoteopen}SIGA{\isacharunderscore}{\kern0pt}Truth{\isadigit{0}}{\isachardot}{\kern0pt}SGR{\isacharunderscore}{\kern0pt}Node{\isachardoublequoteclose}\isanewline%
}%
\SNIP{SIGA-Paper-Statements:theory:SIGA-Paper-Statements-55}{%
\ \ \ \ {\isachardoublequoteopen}SIGA{\isacharunderscore}{\kern0pt}Truth{\isadigit{0}}{\isachardot}{\kern0pt}SGR{\isacharunderscore}{\kern0pt}TGen{\isachardoublequoteclose}\ {\isachardoublequoteopen}SIGA{\isacharunderscore}{\kern0pt}Veblen{\isachardot}{\kern0pt}SGV{\isacharunderscore}{\kern0pt}Gen{\isachardoublequoteclose}\ {\isachardoublequoteopen}SIGA{\isacharunderscore}{\kern0pt}Veblen{\isachardot}{\kern0pt}SGV{\isacharunderscore}{\kern0pt}Kit{\isachardoublequoteclose}\ {\isachardoublequoteopen}SIGA{\isacharunderscore}{\kern0pt}Veblen{\isachardot}{\kern0pt}SGV{\isacharunderscore}{\kern0pt}TI{\isachardoublequoteclose}\isanewline%
}%
\SNIP{SIGA-Paper-Statements:theory:SIGA-Paper-Statements-56}{%
\ \ \ \ {\isachardoublequoteopen}SIGA{\isacharunderscore}{\kern0pt}Interp{\isachardot}{\kern0pt}SIT{\isacharunderscore}{\kern0pt}Calc{\isachardoublequoteclose}\ {\isachardoublequoteopen}SIGA{\isacharunderscore}{\kern0pt}Interp{\isachardot}{\kern0pt}SIT{\isacharunderscore}{\kern0pt}Spec{\isachardoublequoteclose}\ {\isachardoublequoteopen}SIGA{\isacharunderscore}{\kern0pt}Interp{\isachardot}{\kern0pt}SIT{\isacharunderscore}{\kern0pt}Acc{\isachardoublequoteclose}\ {\isachardoublequoteopen}SIGA{\isacharunderscore}{\kern0pt}Interp{\isachardot}{\kern0pt}SIT{\isacharunderscore}{\kern0pt}Subst{\isachardoublequoteclose}\isanewline%
}%
\SNIP{SIGA-Paper-Statements:theory:SIGA-Paper-Statements-57}{%
\ \ \ \ {\isachardoublequoteopen}SIGA{\isacharunderscore}{\kern0pt}Interp{\isachardot}{\kern0pt}SIT{\isacharunderscore}{\kern0pt}Arith{\isachardoublequoteclose}\ {\isachardoublequoteopen}SIGA{\isacharunderscore}{\kern0pt}Interp{\isachardot}{\kern0pt}SIT{\isacharunderscore}{\kern0pt}Main{\isachardoublequoteclose}\ {\isachardoublequoteopen}SIGA{\isacharunderscore}{\kern0pt}Interp{\isacharunderscore}{\kern0pt}Adm{\isachardot}{\kern0pt}SIA{\isacharunderscore}{\kern0pt}Sub{\isachardoublequoteclose}\isanewline%
}%
\SNIP{SIGA-Paper-Statements:theory:SIGA-Paper-Statements-58}{%
\ \ \ \ {\isachardoublequoteopen}SIGA{\isacharunderscore}{\kern0pt}Interp{\isacharunderscore}{\kern0pt}Adm{\isachardot}{\kern0pt}SIA{\isacharunderscore}{\kern0pt}Eq{\isachardoublequoteclose}\ {\isachardoublequoteopen}SIGA{\isacharunderscore}{\kern0pt}Interp{\isacharunderscore}{\kern0pt}Adm{\isachardot}{\kern0pt}SIA{\isacharunderscore}{\kern0pt}Work{\isachardoublequoteclose}\ {\isachardoublequoteopen}SIGA{\isacharunderscore}{\kern0pt}Interp{\isacharunderscore}{\kern0pt}Adm{\isachardot}{\kern0pt}SIA{\isacharunderscore}{\kern0pt}Host{\isachardoublequoteclose}\isanewline%
}%
\SNIP{SIGA-Paper-Statements:theory:SIGA-Paper-Statements-59}{%
\ \ \ \ {\isachardoublequoteopen}IGA{\isacharunderscore}{\kern0pt}OT{\isacharunderscore}{\kern0pt}Kit{\isachardot}{\kern0pt}OT{\isacharunderscore}{\kern0pt}Pedigree{\isachardoublequoteclose}\ {\isachardoublequoteopen}IGA{\isacharunderscore}{\kern0pt}OT{\isacharunderscore}{\kern0pt}Bridge{\isachardot}{\kern0pt}OTW{\isacharunderscore}{\kern0pt}B{\isadigit{8}}{\isadigit{7}}{\isachardoublequoteclose}\ {\isachardoublequoteopen}SIGA{\isacharunderscore}{\kern0pt}B{\isadigit{8}}{\isadigit{7}}W{\isachardot}{\kern0pt}B{\isadigit{8}}{\isadigit{7}}W{\isacharunderscore}{\kern0pt}HOL{\isachardoublequoteclose}\ {\isachardoublequoteopen}SIGA{\isacharunderscore}{\kern0pt}B{\isadigit{8}}{\isadigit{7}}{\isacharunderscore}{\kern0pt}Cite{\isachardot}{\kern0pt}B{\isadigit{8}}{\isadigit{7}}C{\isacharunderscore}{\kern0pt}H{\isachardoublequoteclose}\isanewline%
}%
\SNIP{SIGA-Paper-Statements:theory:SIGA-Paper-Statements-60}{%
\ \ \ \ {\isachardoublequoteopen}SIGA{\isacharunderscore}{\kern0pt}B{\isadigit{8}}{\isadigit{7}}{\isacharunderscore}{\kern0pt}Cite{\isachardot}{\kern0pt}B{\isadigit{8}}{\isadigit{7}}C{\isacharunderscore}{\kern0pt}Bound{\isachardoublequoteclose}\ {\isachardoublequoteopen}SIGA{\isacharunderscore}{\kern0pt}B{\isadigit{8}}{\isadigit{7}}{\isacharunderscore}{\kern0pt}Cite{\isachardot}{\kern0pt}B{\isadigit{8}}{\isadigit{7}}C{\isacharunderscore}{\kern0pt}W{\isachardoublequoteclose}\ {\isachardoublequoteopen}ID{\isadigit{1}}{\isacharunderscore}{\kern0pt}Sec{\isadigit{3}}{\isachardot}{\kern0pt}ID{\isadigit{1}}S{\isacharunderscore}{\kern0pt}Rel{\isachardoublequoteclose}\ {\isachardoublequoteopen}ID{\isadigit{1}}{\isacharunderscore}{\kern0pt}Sec{\isadigit{3}}{\isachardot}{\kern0pt}ID{\isadigit{1}}S{\isacharunderscore}{\kern0pt}H{\isachardoublequoteclose}\isanewline%
}%
\SNIP{SIGA-Paper-Statements:theory:SIGA-Paper-Statements-61}{%
\ \ \ \ {\isachardoublequoteopen}ID{\isadigit{1}}{\isacharunderscore}{\kern0pt}Inf{\isachardot}{\kern0pt}ID{\isadigit{1}}I{\isacharunderscore}{\kern0pt}Syn{\isachardoublequoteclose}\ {\isachardoublequoteopen}ID{\isadigit{1}}{\isacharunderscore}{\kern0pt}Inf{\isachardot}{\kern0pt}ID{\isadigit{1}}I{\isacharunderscore}{\kern0pt}Sys{\isachardoublequoteclose}\ {\isachardoublequoteopen}ID{\isadigit{1}}{\isacharunderscore}{\kern0pt}Inf{\isachardot}{\kern0pt}ID{\isadigit{1}}I{\isacharunderscore}{\kern0pt}Cut{\isachardoublequoteclose}\ {\isachardoublequoteopen}ID{\isadigit{1}}{\isacharunderscore}{\kern0pt}Inf{\isachardot}{\kern0pt}ID{\isadigit{1}}I{\isacharunderscore}{\kern0pt}Bound{\isachardoublequoteclose}\ {\isachardoublequoteopen}ID{\isadigit{1}}{\isacharunderscore}{\kern0pt}Inf{\isachardot}{\kern0pt}ID{\isadigit{1}}I{\isacharunderscore}{\kern0pt}Emb{\isachardoublequoteclose}\isanewline%
}%
\SNIP{SIGA-Paper-Statements:theory:SIGA-Paper-Statements-62}{%
\ \ \ \ {\isachardoublequoteopen}ID{\isadigit{1}}{\isacharunderscore}{\kern0pt}Inf{\isachardot}{\kern0pt}ID{\isadigit{1}}I{\isacharunderscore}{\kern0pt}Star{\isachardoublequoteclose}\ {\isachardoublequoteopen}ID{\isadigit{1}}{\isacharunderscore}{\kern0pt}Inf{\isachardot}{\kern0pt}ID{\isadigit{1}}I{\isacharunderscore}{\kern0pt}Om{\isachardoublequoteclose}\ {\isachardoublequoteopen}ID{\isadigit{1}}{\isacharunderscore}{\kern0pt}Inf{\isachardot}{\kern0pt}ID{\isadigit{1}}I{\isacharunderscore}{\kern0pt}Ax{\isachardoublequoteclose}\ {\isachardoublequoteopen}ID{\isadigit{1}}{\isacharunderscore}{\kern0pt}Inf{\isachardot}{\kern0pt}ID{\isadigit{1}}I{\isacharunderscore}{\kern0pt}PL{\isadigit{1}}{\isachardoublequoteclose}\ {\isachardoublequoteopen}ID{\isadigit{1}}{\isacharunderscore}{\kern0pt}Inf{\isachardot}{\kern0pt}ID{\isadigit{1}}I{\isacharunderscore}{\kern0pt}Thm{\isachardoublequoteclose}\isanewline%
}%
\SNIP{SIGA-Paper-Statements:theory:SIGA-Paper-Statements-63}{%
\ \ \ \ {\isachardoublequoteopen}SIGA{\isacharunderscore}{\kern0pt}Interp{\isacharunderscore}{\kern0pt}CV{\isadigit{5}}{\isachardot}{\kern0pt}CV{\isadigit{5}}{\isacharunderscore}{\kern0pt}Spec{\isachardoublequoteclose}\ {\isachardoublequoteopen}SIGA{\isacharunderscore}{\kern0pt}Interp{\isacharunderscore}{\kern0pt}CV{\isadigit{5}}{\isachardot}{\kern0pt}CV{\isadigit{5}}{\isacharunderscore}{\kern0pt}Code{\isachardoublequoteclose}\ {\isachardoublequoteopen}IDV{\isacharunderscore}{\kern0pt}Fin{\isachardot}{\kern0pt}IDV{\isacharunderscore}{\kern0pt}Ax{\isachardoublequoteclose}\ {\isachardoublequoteopen}IDV{\isacharunderscore}{\kern0pt}Fin{\isachardot}{\kern0pt}IDV{\isacharunderscore}{\kern0pt}PL{\isadigit{1}}{\isachardoublequoteclose}\isanewline%
}%
\SNIP{SIGA-Paper-Statements:theory:SIGA-Paper-Statements-64}{%
\ \ \ \ {\isachardoublequoteopen}IDV{\isacharunderscore}{\kern0pt}Fin{\isachardot}{\kern0pt}IDV{\isacharunderscore}{\kern0pt}Kit{\isachardoublequoteclose}\ {\isachardoublequoteopen}IDV{\isacharunderscore}{\kern0pt}Inf{\isachardot}{\kern0pt}IDV{\isacharunderscore}{\kern0pt}Sys{\isachardoublequoteclose}\ {\isachardoublequoteopen}IDV{\isacharunderscore}{\kern0pt}Inf{\isachardot}{\kern0pt}IDV{\isacharunderscore}{\kern0pt}Cut{\isachardoublequoteclose}\ {\isachardoublequoteopen}IDV{\isacharunderscore}{\kern0pt}Inf{\isachardot}{\kern0pt}IDV{\isacharunderscore}{\kern0pt}Bound{\isachardoublequoteclose}\ {\isachardoublequoteopen}IDV{\isacharunderscore}{\kern0pt}Inf{\isachardot}{\kern0pt}IDV{\isacharunderscore}{\kern0pt}Emb{\isachardoublequoteclose}\isanewline%
}%
\SNIP{SIGA-Paper-Statements:theory:SIGA-Paper-Statements-65}{%
\ \ \ \ {\isachardoublequoteopen}IDV{\isacharunderscore}{\kern0pt}Inf{\isachardot}{\kern0pt}IDV{\isacharunderscore}{\kern0pt}Star{\isachardoublequoteclose}\ {\isachardoublequoteopen}IDV{\isacharunderscore}{\kern0pt}Inf{\isachardot}{\kern0pt}IDV{\isacharunderscore}{\kern0pt}Om{\isachardoublequoteclose}\ {\isachardoublequoteopen}IDV{\isacharunderscore}{\kern0pt}Inf{\isachardot}{\kern0pt}IDV{\isacharunderscore}{\kern0pt}Prop{\isadigit{2}}{\isachardoublequoteclose}\ {\isachardoublequoteopen}IDV{\isacharunderscore}{\kern0pt}Inf{\isachardot}{\kern0pt}IDV{\isacharunderscore}{\kern0pt}Prop{\isachardoublequoteclose}\ {\isachardoublequoteopen}IDV{\isacharunderscore}{\kern0pt}Inf{\isachardot}{\kern0pt}IDV{\isacharunderscore}{\kern0pt}Thm{\isachardoublequoteclose}\isanewline%
}%
\SNIP{SIGA-Paper-Statements:theory:SIGA-Paper-Statements-66}{%
\ \ \ \ {\isachardoublequoteopen}IDW{\isacharunderscore}{\kern0pt}Gate{\isachardot}{\kern0pt}IDW{\isacharunderscore}{\kern0pt}W{\isachardoublequoteclose}\ {\isachardoublequoteopen}IDW{\isacharunderscore}{\kern0pt}Gate{\isachardot}{\kern0pt}IDW{\isacharunderscore}{\kern0pt}Rel{\isachardoublequoteclose}\ {\isachardoublequoteopen}IDW{\isacharunderscore}{\kern0pt}Gate{\isachardot}{\kern0pt}IDW{\isacharunderscore}{\kern0pt}H{\isachardoublequoteclose}\ {\isachardoublequoteopen}IDW{\isacharunderscore}{\kern0pt}Fin{\isachardot}{\kern0pt}IDW{\isacharunderscore}{\kern0pt}Fin{\isachardoublequoteclose}\ {\isachardoublequoteopen}IDW{\isacharunderscore}{\kern0pt}Inf{\isachardot}{\kern0pt}IDW{\isacharunderscore}{\kern0pt}Sys{\isachardoublequoteclose}\isanewline%
}%
\SNIP{SIGA-Paper-Statements:theory:SIGA-Paper-Statements-67}{%
\ \ \ \ {\isachardoublequoteopen}IDW{\isacharunderscore}{\kern0pt}Inf{\isachardot}{\kern0pt}IDW{\isacharunderscore}{\kern0pt}Cut{\isachardoublequoteclose}\ {\isachardoublequoteopen}IDW{\isacharunderscore}{\kern0pt}Inf{\isachardot}{\kern0pt}IDW{\isacharunderscore}{\kern0pt}Bound{\isachardoublequoteclose}\ {\isachardoublequoteopen}IDW{\isacharunderscore}{\kern0pt}Inf{\isachardot}{\kern0pt}IDW{\isacharunderscore}{\kern0pt}Emb{\isachardoublequoteclose}\ {\isachardoublequoteopen}IDW{\isacharunderscore}{\kern0pt}Inf{\isachardot}{\kern0pt}IDW{\isacharunderscore}{\kern0pt}Star{\isachardoublequoteclose}\ {\isachardoublequoteopen}IDW{\isacharunderscore}{\kern0pt}Inf{\isachardot}{\kern0pt}IDW{\isacharunderscore}{\kern0pt}Om{\isachardoublequoteclose}\isanewline%
}%
\SNIP{SIGA-Paper-Statements:theory:SIGA-Paper-Statements-68}{%
\ \ \ \ {\isachardoublequoteopen}IDW{\isacharunderscore}{\kern0pt}Inf{\isachardot}{\kern0pt}IDW{\isacharunderscore}{\kern0pt}Prop{\isadigit{2}}{\isachardoublequoteclose}\ {\isachardoublequoteopen}IDW{\isacharunderscore}{\kern0pt}Inf{\isachardot}{\kern0pt}IDW{\isacharunderscore}{\kern0pt}Prop{\isachardoublequoteclose}\ {\isachardoublequoteopen}IDW{\isacharunderscore}{\kern0pt}Inf{\isachardot}{\kern0pt}IDW{\isacharunderscore}{\kern0pt}Thm{\isachardoublequoteclose}\ {\isachardoublequoteopen}IDW{\isacharunderscore}{\kern0pt}Inf{\isachardot}{\kern0pt}IDW{\isacharunderscore}{\kern0pt}WDesc{\isachardoublequoteclose}\ {\isachardoublequoteopen}IDW{\isacharunderscore}{\kern0pt}Inf{\isachardot}{\kern0pt}IDW{\isacharunderscore}{\kern0pt}Desc{\isachardoublequoteclose}\isanewline%
}%
\SNIP{SIGA-Paper-Statements:theory:SIGA-Paper-Statements-69}{%
\ \ \ \ {\isachardoublequoteopen}SIGA{\isacharunderscore}{\kern0pt}OT{\isachardot}{\kern0pt}SGO{\isacharunderscore}{\kern0pt}CNFOrd{\isachardoublequoteclose}\ {\isachardoublequoteopen}SIGA{\isacharunderscore}{\kern0pt}Leveled{\isacharunderscore}{\kern0pt}Table{\isachardot}{\kern0pt}LVG{\isacharunderscore}{\kern0pt}Laws{\isachardoublequoteclose}\ {\isachardoublequoteopen}SIGA{\isacharunderscore}{\kern0pt}Leveled{\isacharunderscore}{\kern0pt}Table{\isachardot}{\kern0pt}LVN{\isacharunderscore}{\kern0pt}Cmp{\isachardoublequoteclose}\isanewline%
}%
\SNIP{SIGA-Paper-Statements:theory:SIGA-Paper-Statements-70}{%
\ \ \ \ {\isachardoublequoteopen}SIGA{\isacharunderscore}{\kern0pt}Levels{\isacharunderscore}{\kern0pt}CNF{\isachardot}{\kern0pt}SGC{\isacharunderscore}{\kern0pt}AccAll{\isachardoublequoteclose}\ {\isachardoublequoteopen}SIGA{\isacharunderscore}{\kern0pt}LvlNot{\isacharunderscore}{\kern0pt}P{\isadigit{0}}{\isachardot}{\kern0pt}LNP{\isacharunderscore}{\kern0pt}Lit{\isachardoublequoteclose}\ {\isachardoublequoteopen}SIGA{\isacharunderscore}{\kern0pt}Leveled{\isacharunderscore}{\kern0pt}BdMot{\isachardot}{\kern0pt}LBM{\isacharunderscore}{\kern0pt}Skel{\isachardoublequoteclose}\isanewline%
}%
\SNIP{SIGA-Paper-Statements:theory:SIGA-Paper-Statements-71}{%
\ \ \ \ {\isachardoublequoteopen}SIGA{\isacharunderscore}{\kern0pt}Leveled{\isacharunderscore}{\kern0pt}BdMot{\isachardot}{\kern0pt}LBM{\isacharunderscore}{\kern0pt}Step{\isachardoublequoteclose}\ {\isachardoublequoteopen}SIGA{\isacharunderscore}{\kern0pt}Leveled{\isacharunderscore}{\kern0pt}Cell{\isachardot}{\kern0pt}LCL{\isacharunderscore}{\kern0pt}IN{\isachardoublequoteclose}\ {\isachardoublequoteopen}SIGA{\isacharunderscore}{\kern0pt}Leveled{\isacharunderscore}{\kern0pt}Code{\isachardot}{\kern0pt}LCD{\isacharunderscore}{\kern0pt}Inst{\isachardoublequoteclose}\isanewline%
}%
\SNIP{SIGA-Paper-Statements:theory:SIGA-Paper-Statements-72}{%
\ \ \ \ {\isachardoublequoteopen}SIGA{\isacharunderscore}{\kern0pt}Leveled{\isacharunderscore}{\kern0pt}Code{\isachardot}{\kern0pt}LCD{\isacharunderscore}{\kern0pt}Pair{\isachardoublequoteclose}\ {\isachardoublequoteopen}SIGA{\isacharunderscore}{\kern0pt}Leveled{\isacharunderscore}{\kern0pt}Code{\isachardot}{\kern0pt}LCD{\isacharunderscore}{\kern0pt}Codes{\isachardoublequoteclose}\ {\isachardoublequoteopen}SIGA{\isacharunderscore}{\kern0pt}Leveled{\isacharunderscore}{\kern0pt}Code{\isachardot}{\kern0pt}LCD{\isacharunderscore}{\kern0pt}NonCode{\isachardoublequoteclose}\isanewline%
}%
\SNIP{SIGA-Paper-Statements:theory:SIGA-Paper-Statements-73}{%
\ \ \ \ {\isachardoublequoteopen}SIGA{\isacharunderscore}{\kern0pt}Leveled{\isacharunderscore}{\kern0pt}Code{\isachardot}{\kern0pt}LCD{\isacharunderscore}{\kern0pt}Bnd{\isachardoublequoteclose}\ {\isachardoublequoteopen}SIGA{\isacharunderscore}{\kern0pt}Leveled{\isacharunderscore}{\kern0pt}Cross{\isachardot}{\kern0pt}LCX{\isacharunderscore}{\kern0pt}Kit{\isachardoublequoteclose}\ {\isachardoublequoteopen}SIGA{\isacharunderscore}{\kern0pt}Leveled{\isacharunderscore}{\kern0pt}Cross{\isachardot}{\kern0pt}LCX{\isacharunderscore}{\kern0pt}Con{\isachardoublequoteclose}\isanewline%
}%
\SNIP{SIGA-Paper-Statements:theory:SIGA-Paper-Statements-74}{%
\ \ \ \ {\isachardoublequoteopen}IGA{\isacharunderscore}{\kern0pt}CNF{\isacharunderscore}{\kern0pt}Kit{\isachardot}{\kern0pt}Ord{\isacharunderscore}{\kern0pt}Order{\isachardoublequoteclose}\ {\isachardoublequoteopen}SIGA{\isacharunderscore}{\kern0pt}LvlNot{\isacharunderscore}{\kern0pt}P{\isadigit{0}}{\isachardot}{\kern0pt}LNP{\isacharunderscore}{\kern0pt}Order{\isachardoublequoteclose}\ {\isachardoublequoteopen}SIGA{\isacharunderscore}{\kern0pt}Leveled{\isacharunderscore}{\kern0pt}Cell{\isachardot}{\kern0pt}LCL{\isacharunderscore}{\kern0pt}CO{\isachardoublequoteclose}\isanewline%
}%
\SNIP{SIGA-Paper-Statements:theory:SIGA-Paper-Statements-75}{%
\ \ \ \ {\isachardoublequoteopen}SIGA{\isacharunderscore}{\kern0pt}Leveled{\isacharunderscore}{\kern0pt}Cell{\isachardot}{\kern0pt}LCL{\isacharunderscore}{\kern0pt}Con{\isachardoublequoteclose}\ {\isachardoublequoteopen}SIGA{\isacharunderscore}{\kern0pt}Leveled{\isacharunderscore}{\kern0pt}Cross{\isachardot}{\kern0pt}LCX{\isacharunderscore}{\kern0pt}CO{\isachardoublequoteclose}\ {\isachardoublequoteopen}SIGA{\isacharunderscore}{\kern0pt}Leveled{\isacharunderscore}{\kern0pt}Cross{\isachardot}{\kern0pt}LCX{\isacharunderscore}{\kern0pt}X{\isachardoublequoteclose}\isanewline%
}%
\SNIP{SIGA-Paper-Statements:theory:SIGA-Paper-Statements-76}{%
\ \ \ \ {\isachardoublequoteopen}SIGA{\isacharunderscore}{\kern0pt}TC{\isadigit{0}}{\isachardot}{\kern0pt}TC{\isadigit{0}}{\isacharunderscore}{\kern0pt}Found{\isachardoublequoteclose}\ {\isachardoublequoteopen}SIGA{\isacharunderscore}{\kern0pt}TC{\isadigit{0}}{\isachardot}{\kern0pt}TC{\isadigit{0}}{\isacharunderscore}{\kern0pt}Univ{\isachardoublequoteclose}\ {\isachardoublequoteopen}SIGA{\isacharunderscore}{\kern0pt}TC{\isadigit{0}}{\isachardot}{\kern0pt}TC{\isadigit{0}}{\isacharunderscore}{\kern0pt}Fire{\isachardoublequoteclose}\ {\isachardoublequoteopen}SIGA{\isacharunderscore}{\kern0pt}TC{\isadigit{0}}{\isacharunderscore}{\kern0pt}Mem{\isachardot}{\kern0pt}TCM{\isacharunderscore}{\kern0pt}Mem{\isachardoublequoteclose}\isanewline%
}%
\SNIP{SIGA-Paper-Statements:theory:SIGA-Paper-Statements-77}{%
\ \ \ \ {\isachardoublequoteopen}SIGA{\isacharunderscore}{\kern0pt}TC{\isadigit{0}}{\isacharunderscore}{\kern0pt}Mem{\isachardot}{\kern0pt}TCM{\isacharunderscore}{\kern0pt}Inst{\isachardoublequoteclose}\ {\isachardoublequoteopen}SIGA{\isacharunderscore}{\kern0pt}TC{\isadigit{0}}{\isacharunderscore}{\kern0pt}Set{\isachardot}{\kern0pt}TCS{\isacharunderscore}{\kern0pt}Set{\isachardoublequoteclose}\ {\isachardoublequoteopen}SIGA{\isacharunderscore}{\kern0pt}TC{\isadigit{0}}{\isacharunderscore}{\kern0pt}Set{\isachardot}{\kern0pt}TCS{\isacharunderscore}{\kern0pt}All{\isachardoublequoteclose}\ {\isachardoublequoteopen}SIGA{\isacharunderscore}{\kern0pt}TC{\isadigit{0}}{\isacharunderscore}{\kern0pt}Set{\isachardot}{\kern0pt}TCS{\isacharunderscore}{\kern0pt}Down{\isachardoublequoteclose}\isanewline%
}%
\SNIP{SIGA-Paper-Statements:theory:SIGA-Paper-Statements-78}{%
\ \ \ \ {\isachardoublequoteopen}RGA{\isacharunderscore}{\kern0pt}SRI{\isachardot}{\kern0pt}RK{\isacharunderscore}{\kern0pt}Check{\isadigit{3}}{\isachardoublequoteclose}\ {\isachardoublequoteopen}SIGA{\isacharunderscore}{\kern0pt}Upper{\isacharunderscore}{\kern0pt}OT{\isachardot}{\kern0pt}SGK{\isacharunderscore}{\kern0pt}Tab{\isachardoublequoteclose}\ {\isachardoublequoteopen}SIGA{\isacharunderscore}{\kern0pt}Leveled{\isacharunderscore}{\kern0pt}OmH{\isadigit{4}}{\isachardot}{\kern0pt}LO{\isadigit{4}}{\isacharunderscore}{\kern0pt}Sep{\isachardoublequoteclose}\isanewline%
}%
\SNIP{SIGA-Paper-Statements:theory:SIGA-Paper-Statements-79}{%
\ \ \ \ {\isachardoublequoteopen}SIGA{\isacharunderscore}{\kern0pt}Goedel{\isadigit{2}}{\isacharunderscore}{\kern0pt}Tab{\isachardot}{\kern0pt}HGT{\isacharunderscore}{\kern0pt}Ix{\isachardoublequoteclose}\ {\isachardoublequoteopen}SIGA{\isacharunderscore}{\kern0pt}Goedel{\isadigit{2}}{\isacharunderscore}{\kern0pt}Tab{\isachardot}{\kern0pt}HGT{\isacharunderscore}{\kern0pt}Inst{\isachardoublequoteclose}\ {\isachardoublequoteopen}SIGA{\isacharunderscore}{\kern0pt}Sep{\isacharunderscore}{\kern0pt}Own{\isacharunderscore}{\kern0pt}Sc{\isachardot}{\kern0pt}SGSC{\isacharunderscore}{\kern0pt}Main{\isachardoublequoteclose}\isanewline%
}%
\SNIP{SIGA-Paper-Statements:theory:SIGA-Paper-Statements-80}{%
\ \ \ \ {\isachardoublequoteopen}SIGA{\isacharunderscore}{\kern0pt}Leveled{\isacharunderscore}{\kern0pt}Close{\isachardot}{\kern0pt}LCZ{\isacharunderscore}{\kern0pt}Facts{\isachardoublequoteclose}\ {\isachardoublequoteopen}IGA{\isacharunderscore}{\kern0pt}Univ{\isacharunderscore}{\kern0pt}NotPG{\isachardot}{\kern0pt}UV{\isacharunderscore}{\kern0pt}NotPG{\isachardoublequoteclose}\ {\isachardoublequoteopen}SIGA{\isacharunderscore}{\kern0pt}B{\isadigit{8}}{\isadigit{7}}W{\isacharunderscore}{\kern0pt}Emb{\isachardot}{\kern0pt}BWE{\isacharunderscore}{\kern0pt}Emb{\isachardoublequoteclose}\isanewline%
}%
\SNIP{SIGA-Paper-Statements:theory:SIGA-Paper-Statements-81}{%
\ \ \ \ {\isachardoublequoteopen}SIGA{\isacharunderscore}{\kern0pt}Ctl{\isacharunderscore}{\kern0pt}Slot{\isachardot}{\kern0pt}SGFR{\isacharunderscore}{\kern0pt}Ctl{\isachardoublequoteclose}\ {\isachardoublequoteopen}SIGA{\isacharunderscore}{\kern0pt}Truth{\isadigit{0}}{\isacharunderscore}{\kern0pt}Rfn{\isachardot}{\kern0pt}SGR{\isacharunderscore}{\kern0pt}Rfn{\isachardoublequoteclose}\ {\isachardoublequoteopen}SIGA{\isacharunderscore}{\kern0pt}BH{\isacharunderscore}{\kern0pt}B{\isadigit{8}}{\isadigit{7}}{\isachardot}{\kern0pt}SGBB{\isacharunderscore}{\kern0pt}WF{\isachardoublequoteclose}\isanewline%
}%
\SNIP{SIGA-Paper-Statements:theory:SIGA-Paper-Statements-82}{%
\isakeywordTWO{begin}%
\endisatagtheory
{\isafoldtheory}%
\isadelimtheory
\endisadelimtheory
\SNIPTEXT{\begin{isamarkuptext}%
A document-only theory: it proves nothing and defines nothing.  For each Isabelle name
  that the SIGA paper (\isa{doc{\isacharslash}{\kern0pt}siga}) shows, it has one \isa{thm} command naming the fact,
  followed by the fact's statement as Isabelle prints it (a \isa{thm} antiquotation in a
  \isa{text{\isacharunderscore}{\kern0pt}raw} block): a theorem by its name, a defined constant by its defining equation
  \isa{NAME{\isacharunderscore}{\kern0pt}def} (a recursive function by \isa{NAME{\isachardot}{\kern0pt}simps}), a locale by its predicate
  \isa{NAME{\isacharunderscore}{\kern0pt}def} and the assumptions it adds (\isa{NAME{\isacharunderscore}{\kern0pt}axioms{\isacharunderscore}{\kern0pt}def}) where they exist, an
  inductive judgment by its introduction rules.  The facts stand inside the context of the locale
  that states them.  The sections follow the paper's outline (sections 3 to 9), then the
  follow-on results of 2026-11-30 (the controls for the table conditions, the user kit of section
  10, the sentences and bridges of the comparison section), then the appendix table of results
  left out of this version, then every fact of those main sections stated in a locale
  with a predicate, EXPORTED from the locale (the locale predicate, applied to the parameters, is a
  premise; inside the context the qualified name \isa{L{\isachardot}{\kern0pt}NAME} is the exported fact).  The
  snippet of the fact \isa{NAME} is \isa{SIGA{\isacharminus}{\kern0pt}Paper{\isacharminus}{\kern0pt}Statements{\isacharcolon}{\kern0pt}thm{\isacharcolon}{\kern0pt}NAME{\isacharminus}{\kern0pt}k}, every underscore
  of \isa{NAME} written as a hyphen and the name cut at its first dot; line 0 is the command,
  line 1 the printed statement, lines 2, 3, ... its continuation where Isabelle breaks it; the
  second, third, ... \isa{thm} command of the same name gets the suffix \isa{{\isacharplus}{\kern0pt}{\isadigit{1}}},
  \isa{{\isacharplus}{\kern0pt}{\isadigit{2}}}, ... before the line number.  Generated by \isa{tools{\isacharslash}{\kern0pt}gen{\isachardot}{\kern0pt}py}.%
\end{isamarkuptext}}\isamarkuptrue%
\isadelimdocument
\endisadelimdocument
\isatagdocument%
}%
\SNIP{SIGA-Paper-Statements:thm:sri-ord-def-0}{%
\isakeywordONE{thm}\isamarkupfalse%
\ sri{\isacharunderscore}{\kern0pt}ord{\isacharunderscore}{\kern0pt}def%
\isanewline%
}%
\SNIP{SIGA-Paper-Statements:thm:sri-ord-def-1}{%
\isa{\isaconst{sri{\isacharunderscore}{\kern0pt}ord}\ \isavar{sR}\ {\isasymequiv}\ {\isacharparenleft}{\kern0pt}{\isasymforall}\isabound{r}{\isachardot}{\kern0pt}\ \isaconst{Syntax{\isacharunderscore}{\kern0pt}Term{\isachardot}{\kern0pt}closed}\ {\isacharparenleft}{\kern0pt}\isavar{sR}\ \isabound{r}{\isacharparenright}{\kern0pt}{\isacharparenright}{\kern0pt}\ {\isasymand}\ {\isacharparenleft}{\kern0pt}{\isasymforall}\isabound{r}{\isachardot}{\kern0pt}\ \isaconst{gigc{\isachardot}{\kern0pt}wft}\ {\isacharparenleft}{\kern0pt}\isavar{sR}\ \isabound{r}{\isacharparenright}{\kern0pt}{\isacharparenright}{\kern0pt}}%
}%
\SNIP{SIGA-Paper-Statements:thm:sri-ordv-def-0}{%
\isakeywordONE{thm}\isamarkupfalse%
\ sri{\isacharunderscore}{\kern0pt}ordv{\isacharunderscore}{\kern0pt}def%
\isanewline%
}%
\SNIP{SIGA-Paper-Statements:thm:sri-ordv-def-1}{%
\isa{\isaconst{sri{\isacharunderscore}{\kern0pt}ordv}\ \isavar{slt}\ \isavar{sR}\ {\isasymequiv}\ \isaconst{sri{\isacharunderscore}{\kern0pt}ord}\ \isavar{sR}\ {\isasymand}\ \isaconst{sri{\isacharunderscore}{\kern0pt}ordv{\isacharunderscore}{\kern0pt}axioms}\ \isavar{slt}\ \isavar{sR}}%
}%
\SNIP{SIGA-Paper-Statements:thm:sri-ordv-axioms-def-0}{%
\isakeywordONE{thm}\isamarkupfalse%
\ sri{\isacharunderscore}{\kern0pt}ordv{\isacharunderscore}{\kern0pt}axioms{\isacharunderscore}{\kern0pt}def%
\isanewline%
}%
\SNIP{SIGA-Paper-Statements:thm:sri-ordv-axioms-def-1}{%
\isa{\isaconst{sri{\isacharunderscore}{\kern0pt}ordv{\isacharunderscore}{\kern0pt}axioms}\ \isavar{slt}\ \isavar{sR}\ {\isasymequiv}\ {\isacharparenleft}{\kern0pt}{\isacharparenleft}{\kern0pt}{\isasymforall}\isabound{r}\ \isabound{x}{\isachardot}{\kern0pt}\ {\isasymnot}\ \isavar{slt}\ \isabound{r}\ \isabound{x}\ \isabound{x}{\isacharparenright}{\kern0pt}\ {\isasymand}\ {\isacharparenleft}{\kern0pt}{\isasymforall}\isabound{r}\ \isabound{x}\ \isabound{y}\ \isabound{z}{\isachardot}{\kern0pt}\ \isavar{slt}\ \isabound{r}\ \isabound{x}\ \isabound{y}\ {\isasymlongrightarrow}\ \isavar{slt}\ \isabound{r}\ \isabound{y}\ \isabound{z}\ {\isasymlongrightarrow}\ \isavar{slt}\ \isabound{r}\ \isabound{x}\ \isabound{z}{\isacharparenright}{\kern0pt}{\isacharparenright}{\kern0pt}\ {\isasymand}\ {\isacharparenleft}{\kern0pt}{\isasymforall}\isabound{r}\ \isabound{x}\ \isabound{y}\ \isabound{z}{\isachardot}{\kern0pt}\ {\isasymnot}\ \isavar{slt}\ \isabound{r}\ \isabound{x}\ \isabound{y}\ {\isasymlongrightarrow}\ {\isasymnot}\ \isavar{slt}\ \isabound{r}\ \isabound{y}\ \isabound{z}\ {\isasymlongrightarrow}\ {\isasymnot}\ \isavar{slt}\ \isabound{r}\ \isabound{x}\ \isabound{z}{\isacharparenright}{\kern0pt}\ {\isasymand}\ {\isacharparenleft}{\kern0pt}{\isasymforall}\isabound{r}\ \isabound{x}{\isachardot}{\kern0pt}\ {\isasymnot}\ \isavar{slt}\ \isabound{r}\ \isabound{x}\ {\isadigit{0}}{\isacharparenright}{\kern0pt}\ {\isasymand}\ {\isacharparenleft}{\kern0pt}{\isasymforall}\isabound{r}\ \isabound{a}\ \isabound{b}{\isachardot}{\kern0pt}\ {\isasymexists}\isabound{s}{\isachardot}{\kern0pt}\ \isaconst{rga{\isachardot}{\kern0pt}wosr}\ \isabound{s}\ {\isacharparenleft}{\kern0pt}\isaconst{gigc{\isachardot}{\kern0pt}trmApp}\ {\isacharparenleft}{\kern0pt}\isaconst{gigc{\isachardot}{\kern0pt}trmApp}\ {\isacharparenleft}{\kern0pt}\isavar{sR}\ \isabound{r}{\isacharparenright}{\kern0pt}\ {\isacharparenleft}{\kern0pt}\isaconst{gigc{\isachardot}{\kern0pt}trm{\isacharunderscore}{\kern0pt}num}\ \isabound{a}{\isacharparenright}{\kern0pt}{\isacharparenright}{\kern0pt}\ {\isacharparenleft}{\kern0pt}\isaconst{gigc{\isachardot}{\kern0pt}trm{\isacharunderscore}{\kern0pt}num}\ \isabound{b}{\isacharparenright}{\kern0pt}{\isacharparenright}{\kern0pt}\ {\isasymlbrace}\isavar{slt}\ \isabound{r}\ \isabound{a}\ \isabound{b}{\isasymrbrace}{\isacharparenright}{\kern0pt}}%
}%
\SNIP{SIGA-Paper-Statements:context:rga-0}{%
\isakeywordONE{context}\isamarkupfalse%
\ rga%
}%
\SNIP{SIGA-Paper-Statements:thm:sri-accPhi-def-0}{%
\isakeywordONE{thm}\isamarkupfalse%
\ sri{\isacharunderscore}{\kern0pt}accPhi{\isacharunderscore}{\kern0pt}def%
\isanewline%
}%
\SNIP{SIGA-Paper-Statements:thm:sri-accPhi-def-1}{%
\isa{\isaconst{sri{\isacharunderscore}{\kern0pt}accPhi}\ \isavar{sR}\ {\isasymequiv}\ \isactrlbold A\ \isactrlbold {\isasymcdot}\ {\isacharparenleft}{\kern0pt}\isactrlbold {\isasymlambda}{\isacharparenleft}{\kern0pt}\isactrlbold {\isasymnot}\isaconst{lift}\ {\isadigit{0}}\ {\isadigit{3}}\ \isavar{sR}\ \isactrlbold {\isasymcdot}\ \isactrlbold v\isactrlsub {\isadigit{0}}\ \isactrlbold {\isasymcdot}\ \isaconst{trmVar}\ {\isadigit{1}}\ \isactrlbold {\isasymor}\ \isaconst{trmVar}\ {\isadigit{2}}\ \isactrlbold {\isasymcdot}\ \isactrlbold v\isactrlsub {\isadigit{0}}{\isacharparenright}{\kern0pt}{\isacharparenright}{\kern0pt}}%
}%
\SNIP{SIGA-Paper-Statements:thm:sri-acc-def-0}{%
\isakeywordONE{thm}\isamarkupfalse%
\ sri{\isacharunderscore}{\kern0pt}acc{\isacharunderscore}{\kern0pt}def%
\isanewline%
}%
\SNIP{SIGA-Paper-Statements:thm:sri-acc-def-1}{%
\isa{\isaconst{sri{\isacharunderscore}{\kern0pt}acc}\ \isavar{sR}\ {\isasymequiv}\ \isaconst{trmFix}\ {\isacharparenleft}{\kern0pt}\isactrlbold {\isasymlambda}{\isacharparenleft}{\kern0pt}\isactrlbold {\isasymlambda}\isaconst{sri{\isacharunderscore}{\kern0pt}accPhi}\ \isavar{sR}{\isacharparenright}{\kern0pt}{\isacharparenright}{\kern0pt}}%
}%
\SNIP{SIGA-Paper-Statements:thm:sri-ltT-def-0}{%
\isakeywordONE{thm}\isamarkupfalse%
\ sri{\isacharunderscore}{\kern0pt}ltT{\isacharunderscore}{\kern0pt}def%
\isanewline%
}%
\SNIP{SIGA-Paper-Statements:thm:sri-ltT-def-1}{%
\isa{\isaconst{sri{\isacharunderscore}{\kern0pt}ltT}\ \isavar{a}\ \isavar{b}\ {\isasymequiv}\ \isaconst{gapSub}\ {\isacharparenleft}{\kern0pt}\isactrlbold S\ \isavar{a}{\isacharparenright}{\kern0pt}\ \isavar{b}\ \isactrlbold {\isacharequal}{\kern0pt}\ \isactrlbold {\isadigit{0}}}%
}%
\SNIP{SIGA-Paper-Statements:thm:sri-ltR-def-0}{%
\isakeywordONE{thm}\isamarkupfalse%
\ sri{\isacharunderscore}{\kern0pt}ltR{\isacharunderscore}{\kern0pt}def%
\isanewline%
}%
\SNIP{SIGA-Paper-Statements:thm:sri-ltR-def-1}{%
\isa{\isaconst{sri{\isacharunderscore}{\kern0pt}ltR}\ {\isasymequiv}\ \isactrlbold {\isasymlambda}{\isacharparenleft}{\kern0pt}\isactrlbold {\isasymlambda}\isaconst{sri{\isacharunderscore}{\kern0pt}ltT}\ {\isacharparenleft}{\kern0pt}\isaconst{trmVar}\ {\isadigit{1}}{\isacharparenright}{\kern0pt}\ \isactrlbold v\isactrlsub {\isadigit{0}}{\isacharparenright}{\kern0pt}}%
}%
\SNIP{SIGA-Paper-Statements:thm:sri-ordv-num-0}{%
\isakeywordONE{thm}\isamarkupfalse%
\ sri{\isacharunderscore}{\kern0pt}ordv{\isacharunderscore}{\kern0pt}num%
\isanewline%
}%
\SNIP{SIGA-Paper-Statements:thm:sri-ordv-num-1}{%
\isa{\isaconst{sri{\isacharunderscore}{\kern0pt}ordv}\ \isaconst{sri{\isacharunderscore}{\kern0pt}nlt}\ \isaconst{sri{\isacharunderscore}{\kern0pt}nR}}%
}%
\SNIP{SIGA-Paper-Statements:thm:sri-tab-def-0}{%
\isakeywordONE{thm}\isamarkupfalse%
\ sri{\isacharunderscore}{\kern0pt}tab{\isacharunderscore}{\kern0pt}def%
\isanewline%
}%
\SNIP{SIGA-Paper-Statements:thm:sri-tab-def-1}{%
\isa{\isaconst{sri{\isacharunderscore}{\kern0pt}tab}\ \isavar{slt}\ \isavar{sR}\ \isavar{E}\ \isavar{ar}\ \isavar{lv}\ \isavar{ante}\ {\isasymequiv}\ \isaconst{sri{\isacharunderscore}{\kern0pt}ord}\ \isavar{sR}\ {\isasymand}\ \isaconst{sri{\isacharunderscore}{\kern0pt}tab{\isacharunderscore}{\kern0pt}axioms}\ \isavar{slt}\ \isavar{sR}\ \isavar{E}\ \isavar{ar}\ \isavar{lv}\ \isavar{ante}}%
}%
\SNIP{SIGA-Paper-Statements:thm:sri-tab-axioms-def-0}{%
\isakeywordONE{thm}\isamarkupfalse%
\ sri{\isacharunderscore}{\kern0pt}tab{\isacharunderscore}{\kern0pt}axioms{\isacharunderscore}{\kern0pt}def%
\isanewline%
}%
\SNIP{SIGA-Paper-Statements:thm:sri-tab-axioms-def-1}{%
\isa{\isaconst{sri{\isacharunderscore}{\kern0pt}tab{\isacharunderscore}{\kern0pt}axioms}\ \isavar{slt}\ \isavar{sR}\ \isavar{E}\ \isavar{ar}\ \isavar{lv}\ \isavar{ante}\ {\isasymequiv}\ {\isacharparenleft}{\kern0pt}{\isacharparenleft}{\kern0pt}{\isasymforall}\isabound{k}{\isachardot}{\kern0pt}\ \isabound{k}\ {\isasymin}\ \isavar{E}\ {\isasymlongrightarrow}\ {\isadigit{1}}{\isadigit{0}}\ {\isasymle}\ \isabound{k}{\isacharparenright}{\kern0pt}\ {\isasymand}\ {\isacharparenleft}{\kern0pt}{\isasymforall}\isabound{k}\ \isabound{ts}\ \isabound{{\isasymsigma}}{\isachardot}{\kern0pt}\ \isabound{k}\ {\isasymin}\ \isavar{E}\ {\isasymlongrightarrow}\ \isaconst{length}\ \isabound{ts}\ {\isacharequal}{\kern0pt}\ \isavar{ar}\ \isabound{k}\ {\isasymlongrightarrow}\ \isabound{{\isasymsigma}}\ {\isasymdownharpoonleft}\ \isavar{ante}\ \isabound{k}\ \isabound{ts}\ {\isacharequal}{\kern0pt}\ \isavar{ante}\ \isabound{k}\ {\isacharparenleft}{\kern0pt}\isaconst{map}\ {\isacharparenleft}{\kern0pt}{\isacharparenleft}{\kern0pt}{\isasymdownharpoonleft}{\isacharparenright}{\kern0pt}\ \isabound{{\isasymsigma}}{\isacharparenright}{\kern0pt}\ \isabound{ts}{\isacharparenright}{\kern0pt}{\isacharparenright}{\kern0pt}{\isacharparenright}{\kern0pt}\ {\isasymand}\ {\isacharparenleft}{\kern0pt}{\isasymforall}\isabound{k}\ \isabound{ts}{\isachardot}{\kern0pt}\ \isabound{k}\ {\isasymin}\ \isavar{E}\ {\isasymlongrightarrow}\ \isaconst{length}\ \isabound{ts}\ {\isacharequal}{\kern0pt}\ \isavar{ar}\ \isabound{k}\ {\isasymlongrightarrow}\ {\isacharparenleft}{\kern0pt}{\isasymforall}\isabound{t}{\isasymin}\isaconst{set}\ \isabound{ts}{\isachardot}{\kern0pt}\ \isaconst{gigc{\isachardot}{\kern0pt}wftx}\ \isavar{E}\ \isabound{t}{\isacharparenright}{\kern0pt}\ {\isasymlongrightarrow}\ \isaconst{gigc{\isachardot}{\kern0pt}wftx}\ \isavar{E}\ {\isacharparenleft}{\kern0pt}\isavar{ante}\ \isabound{k}\ \isabound{ts}{\isacharparenright}{\kern0pt}{\isacharparenright}{\kern0pt}\ {\isasymand}\ {\isacharparenleft}{\kern0pt}{\isasymforall}\isabound{k}\ \isabound{ns}{\isachardot}{\kern0pt}\ \isabound{k}\ {\isasymin}\ \isavar{E}\ {\isasymlongrightarrow}\ \isaconst{length}\ \isabound{ns}\ {\isacharequal}{\kern0pt}\ \isavar{ar}\ \isabound{k}\ {\isasymlongrightarrow}\ \isaconst{rga{\isachardot}{\kern0pt}sri{\isacharunderscore}{\kern0pt}gd}\ \isavar{slt}\ \isavar{sR}\ \isavar{E}\ \isavar{lv}\ \isavar{ar}\ {\isacharparenleft}{\kern0pt}\isavar{lv}\ \isabound{k}{\isacharparenright}{\kern0pt}\ {\isacharparenleft}{\kern0pt}if\ {\isadigit{0}}\ {\isacharless}{\kern0pt}\ \isavar{ar}\ \isabound{k}\ then\ \isaconst{hd}\ \isabound{ns}\ else\ {\isadigit{0}}{\isacharparenright}{\kern0pt}\ {\isacharbraceleft}{\kern0pt}{\isacharbraceright}{\kern0pt}\ {\isacharbraceleft}{\kern0pt}{\isacharbraceright}{\kern0pt}\ {\isacharparenleft}{\kern0pt}\isavar{ante}\ \isabound{k}\ {\isacharparenleft}{\kern0pt}\isaconst{map}\ \isaconst{gigc{\isachardot}{\kern0pt}trm{\isacharunderscore}{\kern0pt}num}\ \isabound{ns}{\isacharparenright}{\kern0pt}{\isacharparenright}{\kern0pt}{\isacharparenright}{\kern0pt}\ {\isasymand}\ {\isacharparenleft}{\kern0pt}{\isasymforall}\isabound{k}{\isachardot}{\kern0pt}\ \isabound{k}\ {\isasymin}\ \isavar{E}\ {\isasymlongrightarrow}\ {\isadigit{0}}\ {\isacharless}{\kern0pt}\ \isavar{ar}\ \isabound{k}\ {\isasymlongrightarrow}\ \isaconst{wf{\isacharunderscore}{\kern0pt}on}\ \isactrlbold {\isasymnat}\ {\isacharbraceleft}{\kern0pt}{\isacharparenleft}{\kern0pt}\isabound{x}{\isacharcomma}{\kern0pt}\ \isabound{y}{\isacharparenright}{\kern0pt}{\isachardot}{\kern0pt}\ \isavar{slt}\ {\isacharparenleft}{\kern0pt}\isavar{lv}\ \isabound{k}{\isacharparenright}{\kern0pt}\ \isabound{x}\ \isabound{y}{\isacharbraceright}{\kern0pt}\ {\isasymor}\ {\isacharparenleft}{\kern0pt}{\isasymforall}\isabound{ts}{\isachardot}{\kern0pt}\ \isaconst{length}\ \isabound{ts}\ {\isacharequal}{\kern0pt}\ \isavar{ar}\ \isabound{k}\ {\isasymlongrightarrow}\ {\isacharparenleft}{\kern0pt}{\isasymexists}\isabound{{\isasympsi}}{\isachardot}{\kern0pt}\ \isavar{ante}\ \isabound{k}\ \isabound{ts}\ {\isacharequal}{\kern0pt}\ \isaconst{gigc{\isachardot}{\kern0pt}trmAnd}\ {\isacharparenleft}{\kern0pt}\isaconst{gigc{\isachardot}{\kern0pt}trmApp}\ {\isacharparenleft}{\kern0pt}\isaconst{rga{\isachardot}{\kern0pt}sri{\isacharunderscore}{\kern0pt}acc}\ {\isacharparenleft}{\kern0pt}\isavar{sR}\ {\isacharparenleft}{\kern0pt}\isavar{lv}\ \isabound{k}{\isacharparenright}{\kern0pt}{\isacharparenright}{\kern0pt}{\isacharparenright}{\kern0pt}\ {\isacharparenleft}{\kern0pt}\isaconst{hd}\ \isabound{ts}{\isacharparenright}{\kern0pt}{\isacharparenright}{\kern0pt}\ \isabound{{\isasympsi}}{\isacharparenright}{\kern0pt}{\isacharparenright}{\kern0pt}\ {\isasymor}\ {\isacharparenleft}{\kern0pt}{\isasymforall}\isabound{ns}{\isachardot}{\kern0pt}\ \isaconst{length}\ \isabound{ns}\ {\isacharequal}{\kern0pt}\ \isavar{ar}\ \isabound{k}\ {\isasymlongrightarrow}\ \isaconst{sri{\isacharunderscore}{\kern0pt}ok}\ \isavar{E}\ {\isacharparenleft}{\kern0pt}{\isasymlambda}\isabound{j}{\isachardot}{\kern0pt}\ \isavar{lv}\ \isabound{j}\ {\isacharless}{\kern0pt}\ \isavar{lv}\ \isabound{k}{\isacharparenright}{\kern0pt}\ {\isacharparenleft}{\kern0pt}\isavar{ante}\ \isabound{k}\ {\isacharparenleft}{\kern0pt}\isaconst{map}\ \isaconst{gigc{\isachardot}{\kern0pt}trm{\isacharunderscore}{\kern0pt}num}\ \isabound{ns}{\isacharparenright}{\kern0pt}{\isacharparenright}{\kern0pt}{\isacharparenright}{\kern0pt}{\isacharparenright}{\kern0pt}}%
}%
\SNIP{SIGA-Paper-Statements:thm:sri-ok-0}{%
\isakeywordONE{thm}\isamarkupfalse%
\ sri{\isacharunderscore}{\kern0pt}ok{\isachardot}{\kern0pt}simps%
\isanewline%
}%
\SNIP{SIGA-Paper-Statements:thm:sri-ok-1}{%
\isa{\isaconst{sri{\isacharunderscore}{\kern0pt}ok}\ \isavar{E}\ \isavar{P}\ {\isacharparenleft}{\kern0pt}\isaconst{trmVar}\ \isavar{v}{\isacharparenright}{\kern0pt}\ {\isacharequal}{\kern0pt}\ \isaconst{True}\isasep\isanewline
}%
\SNIP{SIGA-Paper-Statements:thm:sri-ok-2}{%
\isaconst{sri{\isacharunderscore}{\kern0pt}ok}\ \isavar{E}\ \isavar{P}\ {\isacharparenleft}{\kern0pt}\isaconst{trmOpr}\ \isavar{op}\ \isavar{nb}\ \isavar{ts}{\isacharparenright}{\kern0pt}\ {\isacharequal}{\kern0pt}\ {\isacharparenleft}{\kern0pt}{\isacharparenleft}{\kern0pt}\isavar{op}\ {\isasymin}\ \isavar{E}\ {\isasymlongrightarrow}\ \isavar{P}\ \isavar{op}{\isacharparenright}{\kern0pt}\ {\isasymand}\ \isaconst{Ball}\ {\isacharparenleft}{\kern0pt}\isaconst{set}\ \isavar{ts}{\isacharparenright}{\kern0pt}\ {\isacharparenleft}{\kern0pt}\isaconst{sri{\isacharunderscore}{\kern0pt}ok}\ \isavar{E}\ \isavar{P}{\isacharparenright}{\kern0pt}{\isacharparenright}{\kern0pt}}%
}%
\SNIP{SIGA-Paper-Statements:context:rga+1-0}{%
\isakeywordONE{context}\isamarkupfalse%
\ rga%
}%
\SNIP{SIGA-Paper-Statements:thm:gd-var-0}{%
\isakeywordONE{thm}\isamarkupfalse%
\ gd{\isacharunderscore}{\kern0pt}var%
\isanewline%
}%
\SNIP{SIGA-Paper-Statements:thm:gd-var-1}{%
\isa{\isaconst{sri{\isacharunderscore}{\kern0pt}gd}\ \isavar{slt}\ \isavar{sR}\ \isavar{E}\ \isavar{rk}\ \isavar{ar}\ \isavar{r{\isadigit{0}}{\isachardot}{\kern0pt}{\isadigit{0}}}\ \isavar{{\isasymbeta}}\ \isavar{N}\ \isavar{M}\ {\isacharparenleft}{\kern0pt}\isaconst{trmVar}\ \isavar{x}{\isacharparenright}{\kern0pt}}%
}%
\SNIP{SIGA-Paper-Statements:thm:gd-opr-0}{%
\isakeywordONE{thm}\isamarkupfalse%
\ gd{\isacharunderscore}{\kern0pt}opr%
\isanewline%
}%
\SNIP{SIGA-Paper-Statements:thm:gd-opr-1}{%
\isa{{\isasymlbrakk}\isavar{op}\ {\isasymin}\ \isavar{E}\ {\isasymlongrightarrow}\ \isavar{rk}\ \isavar{op}\ {\isacharless}{\kern0pt}\ \isavar{r{\isadigit{0}}{\isachardot}{\kern0pt}{\isadigit{0}}}{\isacharsemicolon}{\kern0pt}\ {\isasymforall}\isabound{t}{\isasymin}\isaconst{set}\ \isavar{ts}{\isachardot}{\kern0pt}\ \isaconst{sri{\isacharunderscore}{\kern0pt}gd}\ \isavar{slt}\ \isavar{sR}\ \isavar{E}\ \isavar{rk}\ \isavar{ar}\ \isavar{r{\isadigit{0}}{\isachardot}{\kern0pt}{\isadigit{0}}}\ \isavar{{\isasymbeta}}\ {\isacharparenleft}{\kern0pt}\isaconst{sri{\isacharunderscore}{\kern0pt}shs}\ \isavar{nb}\ \isavar{N}{\isacharparenright}{\kern0pt}\ {\isacharparenleft}{\kern0pt}\isaconst{sri{\isacharunderscore}{\kern0pt}shs}\ \isavar{nb}\ \isavar{M}{\isacharparenright}{\kern0pt}\ \isabound{t}{\isasymrbrakk}\ {\isasymLongrightarrow}\ \isaconst{sri{\isacharunderscore}{\kern0pt}gd}\ \isavar{slt}\ \isavar{sR}\ \isavar{E}\ \isavar{rk}\ \isavar{ar}\ \isavar{r{\isadigit{0}}{\isachardot}{\kern0pt}{\isadigit{0}}}\ \isavar{{\isasymbeta}}\ \isavar{N}\ \isavar{M}\ {\isacharparenleft}{\kern0pt}\isaconst{trmOpr}\ \isavar{op}\ \isavar{nb}\ \isavar{ts}{\isacharparenright}{\kern0pt}}%
}%
\SNIP{SIGA-Paper-Statements:thm:gd-all-0}{%
\isakeywordONE{thm}\isamarkupfalse%
\ gd{\isacharunderscore}{\kern0pt}all%
\isanewline%
}%
\SNIP{SIGA-Paper-Statements:thm:gd-all-1}{%
\isa{\isaconst{sri{\isacharunderscore}{\kern0pt}gd}\ \isavar{slt}\ \isavar{sR}\ \isavar{E}\ \isavar{rk}\ \isavar{ar}\ \isavar{r{\isadigit{0}}{\isachardot}{\kern0pt}{\isadigit{0}}}\ \isavar{{\isasymbeta}}\ {\isacharparenleft}{\kern0pt}\isaconst{insert}\ {\isadigit{0}}\ {\isacharparenleft}{\kern0pt}\isaconst{Suc}\ {\isacharbackquote}{\kern0pt}\ \isavar{N}{\isacharparenright}{\kern0pt}{\isacharparenright}{\kern0pt}\ {\isacharparenleft}{\kern0pt}\isaconst{Suc}\ {\isacharbackquote}{\kern0pt}\ \isavar{M}{\isacharparenright}{\kern0pt}\ \isavar{b}\ {\isasymLongrightarrow}\ \isaconst{sri{\isacharunderscore}{\kern0pt}gd}\ \isavar{slt}\ \isavar{sR}\ \isavar{E}\ \isavar{rk}\ \isavar{ar}\ \isavar{r{\isadigit{0}}{\isachardot}{\kern0pt}{\isadigit{0}}}\ \isavar{{\isasymbeta}}\ \isavar{N}\ \isavar{M}\ {\isacharparenleft}{\kern0pt}\isactrlbold A\ \isactrlbold {\isasymcdot}\ {\isacharparenleft}{\kern0pt}\isactrlbold {\isasymlambda}\isavar{b}{\isacharparenright}{\kern0pt}{\isacharparenright}{\kern0pt}}%
}%
\SNIP{SIGA-Paper-Statements:thm:gd-inst-0}{%
\isakeywordONE{thm}\isamarkupfalse%
\ gd{\isacharunderscore}{\kern0pt}inst%
\isanewline%
}%
\SNIP{SIGA-Paper-Statements:thm:gd-inst-1}{%
\isa{\isaconst{sri{\isacharunderscore}{\kern0pt}gd}\ \isavar{slt}\ \isavar{sR}\ \isavar{E}\ \isavar{rk}\ \isavar{ar}\ \isavar{r{\isadigit{0}}{\isachardot}{\kern0pt}{\isadigit{0}}}\ \isavar{{\isasymbeta}}\ {\isacharparenleft}{\kern0pt}\isaconst{insert}\ {\isadigit{0}}\ {\isacharparenleft}{\kern0pt}\isaconst{Suc}\ {\isacharbackquote}{\kern0pt}\ \isavar{N}{\isacharparenright}{\kern0pt}{\isacharparenright}{\kern0pt}\ {\isacharparenleft}{\kern0pt}\isaconst{Suc}\ {\isacharbackquote}{\kern0pt}\ \isavar{M}{\isacharparenright}{\kern0pt}\ \isavar{b}\ {\isasymLongrightarrow}\ \isaconst{sri{\isacharunderscore}{\kern0pt}gd}\ \isavar{slt}\ \isavar{sR}\ \isavar{E}\ \isavar{rk}\ \isavar{ar}\ \isavar{r{\isadigit{0}}{\isachardot}{\kern0pt}{\isadigit{0}}}\ \isavar{{\isasymbeta}}\ \isavar{N}\ \isavar{M}\ {\isacharparenleft}{\kern0pt}{\isacharparenleft}{\kern0pt}\isactrlbold {\isasymlambda}\isavar{b}{\isacharparenright}{\kern0pt}\ \isactrlbold {\isasymcdot}\ {\isacharparenleft}{\kern0pt}\isactrlbold n\isavar{n}{\isacharparenright}{\kern0pt}{\isacharparenright}{\kern0pt}}%
}%
\SNIP{SIGA-Paper-Statements:thm:gd-sp-0}{%
\isakeywordONE{thm}\isamarkupfalse%
\ gd{\isacharunderscore}{\kern0pt}sp%
\isanewline%
}%
\SNIP{SIGA-Paper-Statements:thm:gd-sp-1}{%
\isa{{\isasymlbrakk}\isavar{j}\ {\isasymin}\ \isavar{E}{\isacharsemicolon}{\kern0pt}\ \isavar{rk}\ \isavar{j}\ {\isacharequal}{\kern0pt}\ \isavar{r{\isadigit{0}}{\isachardot}{\kern0pt}{\isadigit{0}}}{\isacharsemicolon}{\kern0pt}\ {\isadigit{0}}\ {\isacharless}{\kern0pt}\ \isavar{ar}\ \isavar{j}{\isacharsemicolon}{\kern0pt}\ \isaconst{sri{\isacharunderscore}{\kern0pt}low}\ {\isacharparenleft}{\kern0pt}\isavar{slt}\ \isavar{r{\isadigit{0}}{\isachardot}{\kern0pt}{\isadigit{0}}}{\isacharparenright}{\kern0pt}\ \isavar{{\isasymbeta}}\ \isavar{M}\ \isavar{a}{\isasymrbrakk}\ {\isasymLongrightarrow}\ \isaconst{sri{\isacharunderscore}{\kern0pt}gd}\ \isavar{slt}\ \isavar{sR}\ \isavar{E}\ \isavar{rk}\ \isavar{ar}\ \isavar{r{\isadigit{0}}{\isachardot}{\kern0pt}{\isadigit{0}}}\ \isavar{{\isasymbeta}}\ \isavar{N}\ \isavar{M}\ {\isacharparenleft}{\kern0pt}\isaconst{trmOpr}\ \isavar{j}\ {\isadigit{0}}\ {\isacharbrackleft}{\kern0pt}{\isacharbrackright}{\kern0pt}\ \isactrlbold {\isasymcdot}\ \isavar{a}{\isacharparenright}{\kern0pt}}%
}%
\SNIP{SIGA-Paper-Statements:thm:gd-lt-0}{%
\isakeywordONE{thm}\isamarkupfalse%
\ gd{\isacharunderscore}{\kern0pt}lt%
\isanewline%
}%
\SNIP{SIGA-Paper-Statements:thm:gd-lt-1}{%
\isa{{\isasymlbrakk}\isavar{x}\ {\isasymin}\ \isavar{N}{\isacharsemicolon}{\kern0pt}\ \isaconst{sri{\isacharunderscore}{\kern0pt}gd}\ \isavar{slt}\ \isavar{sR}\ \isavar{E}\ \isavar{rk}\ \isavar{ar}\ \isavar{r{\isadigit{0}}{\isachardot}{\kern0pt}{\isadigit{0}}}\ \isavar{{\isasymbeta}}\ \isavar{N}\ {\isacharparenleft}{\kern0pt}\isaconst{insert}\ \isavar{x}\ \isavar{M}{\isacharparenright}{\kern0pt}\ \isavar{t}{\isasymrbrakk}\ {\isasymLongrightarrow}\ \isaconst{sri{\isacharunderscore}{\kern0pt}gd}\ \isavar{slt}\ \isavar{sR}\ \isavar{E}\ \isavar{rk}\ \isavar{ar}\ \isavar{r{\isadigit{0}}{\isachardot}{\kern0pt}{\isadigit{0}}}\ \isavar{{\isasymbeta}}\ \isavar{N}\ \isavar{M}\ {\isacharparenleft}{\kern0pt}\isactrlbold {\isasymnot}\isavar{sR}\ \isavar{r{\isadigit{0}}{\isachardot}{\kern0pt}{\isadigit{0}}}\ \isactrlbold {\isasymcdot}\ \isaconst{trmVar}\ \isavar{x}\ \isactrlbold {\isasymcdot}\ {\isacharparenleft}{\kern0pt}\isactrlbold n\isavar{{\isasymbeta}}{\isacharparenright}{\kern0pt}\ \isactrlbold {\isasymor}\ \isavar{t}{\isacharparenright}{\kern0pt}}%
}%
\SNIP{SIGA-Paper-Statements:thm:gd-ltn-0}{%
\isakeywordONE{thm}\isamarkupfalse%
\ gd{\isacharunderscore}{\kern0pt}ltn%
\isanewline%
}%
\SNIP{SIGA-Paper-Statements:thm:gd-ltn-1}{%
\isa{{\isasymnot}\ \isavar{slt}\ \isavar{r{\isadigit{0}}{\isachardot}{\kern0pt}{\isadigit{0}}}\ \isavar{n}\ \isavar{{\isasymbeta}}\ {\isasymor}\ \isaconst{sri{\isacharunderscore}{\kern0pt}gd}\ \isavar{slt}\ \isavar{sR}\ \isavar{E}\ \isavar{rk}\ \isavar{ar}\ \isavar{r{\isadigit{0}}{\isachardot}{\kern0pt}{\isadigit{0}}}\ \isavar{{\isasymbeta}}\ \isavar{N}\ \isavar{M}\ \isavar{t}\ {\isasymLongrightarrow}\ \isaconst{sri{\isacharunderscore}{\kern0pt}gd}\ \isavar{slt}\ \isavar{sR}\ \isavar{E}\ \isavar{rk}\ \isavar{ar}\ \isavar{r{\isadigit{0}}{\isachardot}{\kern0pt}{\isadigit{0}}}\ \isavar{{\isasymbeta}}\ \isavar{N}\ \isavar{M}\ {\isacharparenleft}{\kern0pt}\isactrlbold {\isasymnot}\isavar{sR}\ \isavar{r{\isadigit{0}}{\isachardot}{\kern0pt}{\isadigit{0}}}\ \isactrlbold {\isasymcdot}\ {\isacharparenleft}{\kern0pt}\isactrlbold n\isavar{n}{\isacharparenright}{\kern0pt}\ \isactrlbold {\isasymcdot}\ {\isacharparenleft}{\kern0pt}\isactrlbold n\isavar{{\isasymbeta}}{\isacharparenright}{\kern0pt}\ \isactrlbold {\isasymor}\ \isavar{t}{\isacharparenright}{\kern0pt}}%
}%
\SNIP{SIGA-Paper-Statements:thm:gd-eq-0}{%
\isakeywordONE{thm}\isamarkupfalse%
\ gd{\isacharunderscore}{\kern0pt}eq%
\isanewline%
}%
\SNIP{SIGA-Paper-Statements:thm:gd-eq-1}{%
\isa{{\isasymlbrakk}\isavar{x}\ {\isasymin}\ \isavar{N}{\isacharsemicolon}{\kern0pt}\ \isaconst{sri{\isacharunderscore}{\kern0pt}low}\ {\isacharparenleft}{\kern0pt}\isavar{slt}\ \isavar{r{\isadigit{0}}{\isachardot}{\kern0pt}{\isadigit{0}}}{\isacharparenright}{\kern0pt}\ \isavar{{\isasymbeta}}\ \isavar{M}\ \isavar{a}{\isacharsemicolon}{\kern0pt}\ \isaconst{sri{\isacharunderscore}{\kern0pt}gd}\ \isavar{slt}\ \isavar{sR}\ \isavar{E}\ \isavar{rk}\ \isavar{ar}\ \isavar{r{\isadigit{0}}{\isachardot}{\kern0pt}{\isadigit{0}}}\ \isavar{{\isasymbeta}}\ \isavar{N}\ {\isacharparenleft}{\kern0pt}\isaconst{insert}\ \isavar{x}\ \isavar{M}{\isacharparenright}{\kern0pt}\ \isavar{t}{\isasymrbrakk}\ {\isasymLongrightarrow}\ \isaconst{sri{\isacharunderscore}{\kern0pt}gd}\ \isavar{slt}\ \isavar{sR}\ \isavar{E}\ \isavar{rk}\ \isavar{ar}\ \isavar{r{\isadigit{0}}{\isachardot}{\kern0pt}{\isadigit{0}}}\ \isavar{{\isasymbeta}}\ \isavar{N}\ \isavar{M}\ {\isacharparenleft}{\kern0pt}\isactrlbold {\isasymnot}\isaconst{trmVar}\ \isavar{x}\ \isactrlbold {\isacharequal}{\kern0pt}\ \isavar{a}\ \isactrlbold {\isasymor}\ \isavar{t}{\isacharparenright}{\kern0pt}}%
}%
\SNIP{SIGA-Paper-Statements:thm:gd-eqs-0}{%
\isakeywordONE{thm}\isamarkupfalse%
\ gd{\isacharunderscore}{\kern0pt}eqs%
\isanewline%
}%
\SNIP{SIGA-Paper-Statements:thm:gd-eqs-1}{%
\isa{{\isasymlbrakk}\isavar{y}\ {\isasymin}\ \isavar{M}{\isacharsemicolon}{\kern0pt}\ {\isasymnot}\ \isavar{slt}\ \isavar{r{\isadigit{0}}{\isachardot}{\kern0pt}{\isadigit{0}}}\ \isavar{m}\ \isavar{{\isasymbeta}}\ {\isasymor}\ \isaconst{sri{\isacharunderscore}{\kern0pt}gd}\ \isavar{slt}\ \isavar{sR}\ \isavar{E}\ \isavar{rk}\ \isavar{ar}\ \isavar{r{\isadigit{0}}{\isachardot}{\kern0pt}{\isadigit{0}}}\ \isavar{{\isasymbeta}}\ \isavar{N}\ \isavar{M}\ \isavar{t}{\isasymrbrakk}\ {\isasymLongrightarrow}\ \isaconst{sri{\isacharunderscore}{\kern0pt}gd}\ \isavar{slt}\ \isavar{sR}\ \isavar{E}\ \isavar{rk}\ \isavar{ar}\ \isavar{r{\isadigit{0}}{\isachardot}{\kern0pt}{\isadigit{0}}}\ \isavar{{\isasymbeta}}\ \isavar{N}\ \isavar{M}\ {\isacharparenleft}{\kern0pt}\isactrlbold {\isasymnot}\isactrlbold n\isavar{m}\ \isactrlbold {\isacharequal}{\kern0pt}\ \isaconst{trmVar}\ \isavar{y}\ \isactrlbold {\isasymor}\ \isavar{t}{\isacharparenright}{\kern0pt}}%
}%
\SNIP{SIGA-Paper-Statements:thm:gd-eqn-0}{%
\isakeywordONE{thm}\isamarkupfalse%
\ gd{\isacharunderscore}{\kern0pt}eqn%
\isanewline%
}%
\SNIP{SIGA-Paper-Statements:thm:gd-eqn-1}{%
\isa{\isavar{m}\ {\isasymnoteq}\ \isavar{n}\ {\isasymor}\ \isaconst{sri{\isacharunderscore}{\kern0pt}gd}\ \isavar{slt}\ \isavar{sR}\ \isavar{E}\ \isavar{rk}\ \isavar{ar}\ \isavar{r{\isadigit{0}}{\isachardot}{\kern0pt}{\isadigit{0}}}\ \isavar{{\isasymbeta}}\ \isavar{N}\ \isavar{M}\ \isavar{t}\ {\isasymLongrightarrow}\ \isaconst{sri{\isacharunderscore}{\kern0pt}gd}\ \isavar{slt}\ \isavar{sR}\ \isavar{E}\ \isavar{rk}\ \isavar{ar}\ \isavar{r{\isadigit{0}}{\isachardot}{\kern0pt}{\isadigit{0}}}\ \isavar{{\isasymbeta}}\ \isavar{N}\ \isavar{M}\ {\isacharparenleft}{\kern0pt}\isactrlbold {\isasymnot}\isactrlbold n\isavar{m}\ \isactrlbold {\isacharequal}{\kern0pt}\ \isactrlbold n\isavar{n}\ \isactrlbold {\isasymor}\ \isavar{t}{\isacharparenright}{\kern0pt}}%
}%
\SNIP{SIGA-Paper-Statements:context:sri-tab-0}{%
\isakeywordONE{context}\isamarkupfalse%
\ sri{\isacharunderscore}{\kern0pt}tab%
}%
\SNIP{SIGA-Paper-Statements:thm:sri-c-def-0}{%
\isakeywordONE{thm}\isamarkupfalse%
\ sri{\isacharunderscore}{\kern0pt}c{\isacharunderscore}{\kern0pt}def%
\isanewline%
}%
\SNIP{SIGA-Paper-Statements:thm:sri-c-def-1}{%
\isa{\isaconst{sri{\isacharunderscore}{\kern0pt}c}\ \isavar{k}\ {\isasymequiv}\ \isaconst{trmOpr}\ \isavar{k}\ {\isadigit{0}}\ {\isacharbrackleft}{\kern0pt}{\isacharbrackright}{\kern0pt}}%
}%
\SNIP{SIGA-Paper-Statements:thm:sri-F-def-0}{%
\isakeywordONE{thm}\isamarkupfalse%
\ sri{\isacharunderscore}{\kern0pt}F{\isacharunderscore}{\kern0pt}def%
\isanewline%
}%
\SNIP{SIGA-Paper-Statements:thm:sri-F-def-1}{%
\isa{\isaconst{sri{\isacharunderscore}{\kern0pt}F}\ \isavar{k}\ \isavar{ts}\ \isavar{b}\ {\isasymequiv}\ \isaconst{app{\isacharunderscore}{\kern0pt}spine}\ {\isacharparenleft}{\kern0pt}\isaconst{sri{\isacharunderscore}{\kern0pt}c}\ \isavar{k}{\isacharparenright}{\kern0pt}\ {\isacharparenleft}{\kern0pt}\isavar{ts}\ {\isacharat}{\kern0pt}\ {\isacharbrackleft}{\kern0pt}\isavar{b}{\isacharbrackright}{\kern0pt}{\isacharparenright}{\kern0pt}}%
}%
\SNIP{SIGA-Paper-Statements:thm:sri-II-0}{%
\isakeywordONE{thm}\isamarkupfalse%
\ sri{\isacharunderscore}{\kern0pt}II%
\isanewline%
}%
\SNIP{SIGA-Paper-Statements:thm:sri-II-1}{%
\isa{{\isasymlbrakk}\isavar{k}\ {\isasymin}\ \isafree{E}{\isacharsemicolon}{\kern0pt}\ \isaconst{length}\ \isavar{ts}\ {\isacharequal}{\kern0pt}\ \isafree{ar}\ \isavar{k}{\isacharsemicolon}{\kern0pt}\ \isaconst{wftx}\ \isafree{E}\ {\isacharparenleft}{\kern0pt}\isaconst{sri{\isacharunderscore}{\kern0pt}F}\ \isavar{k}\ \isavar{ts}\ \isavar{b}{\isacharparenright}{\kern0pt}{\isacharsemicolon}{\kern0pt}\ {\isasymforall}\isabound{t}{\isasymin}\isaconst{set}\ \isavar{ts}{\isachardot}{\kern0pt}\ \isavar{P}\ {\isasymC}{\isasymlbrakk}\isavar{{\isasymGamma}}\ {\isasymturnstile}\ \isabound{t}\ \isactrlbold N{\isasymrbrakk}{\isacharsemicolon}{\kern0pt}\ \isavar{P}\ {\isasymC}{\isasymlbrakk}\isafree{ante}\ \isavar{k}\ \isavar{ts}\ {\isasymtriangleright}\ \isavar{{\isasymGamma}}\ {\isasymturnstile}\ \isavar{b}{\isasymrbrakk}{\isasymrbrakk}\ {\isasymLongrightarrow}\ \isaconst{sri{\isacharunderscore}{\kern0pt}I}\ \isavar{P}\ \isavar{{\isasymGamma}}\ {\isacharparenleft}{\kern0pt}\isaconst{sri{\isacharunderscore}{\kern0pt}F}\ \isavar{k}\ \isavar{ts}\ \isavar{b}{\isacharparenright}{\kern0pt}}%
}%
\SNIP{SIGA-Paper-Statements:thm:sri-EI-0}{%
\isakeywordONE{thm}\isamarkupfalse%
\ sri{\isacharunderscore}{\kern0pt}EI%
\isanewline%
}%
\SNIP{SIGA-Paper-Statements:thm:sri-EI-1}{%
\isa{{\isasymlbrakk}\isavar{k}\ {\isasymin}\ \isafree{E}{\isacharsemicolon}{\kern0pt}\ \isaconst{length}\ \isavar{ts}\ {\isacharequal}{\kern0pt}\ \isafree{ar}\ \isavar{k}{\isacharsemicolon}{\kern0pt}\ \isaconst{wftx}\ \isafree{E}\ {\isacharparenleft}{\kern0pt}\isaconst{sri{\isacharunderscore}{\kern0pt}F}\ \isavar{k}\ \isavar{ts}\ \isavar{b}{\isacharparenright}{\kern0pt}{\isacharsemicolon}{\kern0pt}\ \isavar{P}\ {\isasymC}{\isasymlbrakk}\isavar{{\isasymGamma}}\ {\isasymturnstile}\ \isaconst{sri{\isacharunderscore}{\kern0pt}F}\ \isavar{k}\ \isavar{ts}\ \isavar{b}{\isasymrbrakk}{\isacharsemicolon}{\kern0pt}\ \isavar{P}\ {\isasymC}{\isasymlbrakk}\isavar{{\isasymGamma}}\ {\isasymturnstile}\ \isafree{ante}\ \isavar{k}\ \isavar{ts}{\isasymrbrakk}{\isasymrbrakk}\ {\isasymLongrightarrow}\ \isaconst{sri{\isacharunderscore}{\kern0pt}E}\ \isavar{P}\ \isavar{{\isasymGamma}}\ \isavar{b}}%
}%
\SNIP{SIGA-Paper-Statements:thm:sri-IBI-0}{%
\isakeywordONE{thm}\isamarkupfalse%
\ sri{\isacharunderscore}{\kern0pt}IBI%
\isanewline%
}%
\SNIP{SIGA-Paper-Statements:thm:sri-IBI-1}{%
\isa{{\isasymlbrakk}\isavar{k}\ {\isasymin}\ \isafree{E}{\isacharsemicolon}{\kern0pt}\ \isaconst{length}\ \isavar{ts}\ {\isacharequal}{\kern0pt}\ \isafree{ar}\ \isavar{k}{\isacharsemicolon}{\kern0pt}\ \isaconst{wftx}\ \isafree{E}\ {\isacharparenleft}{\kern0pt}\isaconst{sri{\isacharunderscore}{\kern0pt}F}\ \isavar{k}\ \isavar{ts}\ \isavar{b}{\isacharparenright}{\kern0pt}{\isacharsemicolon}{\kern0pt}\ {\isasymforall}\isabound{t}{\isasymin}\isaconst{set}\ \isavar{ts}{\isachardot}{\kern0pt}\ \isavar{P}\ {\isasymC}{\isasymlbrakk}\isavar{{\isasymGamma}}\ {\isasymturnstile}\ \isabound{t}\ \isactrlbold N{\isasymrbrakk}{\isacharsemicolon}{\kern0pt}\ {\isasymforall}\isabound{{\isasymphi}}{\isasymin}\isaconst{set}\ {\isacharparenleft}{\kern0pt}\isavar{bnd}\ \isavar{k}\ \isavar{ts}{\isacharparenright}{\kern0pt}{\isachardot}{\kern0pt}\ \isavar{P}\ {\isasymC}{\isasymlbrakk}\isavar{{\isasymGamma}}\ {\isasymturnstile}\ \isabound{{\isasymphi}}{\isasymrbrakk}{\isacharsemicolon}{\kern0pt}\ \isavar{P}\ {\isasymC}{\isasymlbrakk}\isafree{ante}\ \isavar{k}\ \isavar{ts}\ {\isasymtriangleright}\ \isavar{{\isasymGamma}}\ {\isasymturnstile}\ \isavar{b}{\isasymrbrakk}{\isasymrbrakk}\ {\isasymLongrightarrow}\ \isaconst{sri{\isacharunderscore}{\kern0pt}IB}\ \isavar{bnd}\ \isavar{P}\ \isavar{{\isasymGamma}}\ {\isacharparenleft}{\kern0pt}\isaconst{sri{\isacharunderscore}{\kern0pt}F}\ \isavar{k}\ \isavar{ts}\ \isavar{b}{\isacharparenright}{\kern0pt}}%
}%
\SNIP{SIGA-Paper-Statements:thm:sri-I-IB-0}{%
\isakeywordONE{thm}\isamarkupfalse%
\ sri{\isacharunderscore}{\kern0pt}I{\isacharunderscore}{\kern0pt}IB%
\isanewline%
}%
\SNIP{SIGA-Paper-Statements:thm:sri-I-IB-1}{%
\isa{\isaconst{sri{\isacharunderscore}{\kern0pt}I}\ {\isacharequal}{\kern0pt}\ \isaconst{sri{\isacharunderscore}{\kern0pt}IB}\ {\isacharparenleft}{\kern0pt}{\isasymlambda}{\isacharunderscore}{\kern0pt}\ {\isacharunderscore}{\kern0pt}{\isachardot}{\kern0pt}\ {\isacharbrackleft}{\kern0pt}{\isacharbrackright}{\kern0pt}{\isacharparenright}{\kern0pt}}%
}%
\SNIP{SIGA-Paper-Statements:thm:sri-host-def-0}{%
\isakeywordONE{thm}\isamarkupfalse%
\ sri{\isacharunderscore}{\kern0pt}host{\isacharunderscore}{\kern0pt}def%
\isanewline%
}%
\SNIP{SIGA-Paper-Statements:thm:sri-host-def-1}{%
\isa{\isaconst{sri{\isacharunderscore}{\kern0pt}host}\ \isavar{slt}\ \isavar{sR}\ \isavar{E}\ \isavar{ar}\ \isavar{lv}\ \isavar{ante}\ \isavar{X}\ {\isasymequiv}\ \isaconst{sri{\isacharunderscore}{\kern0pt}tab}\ \isavar{slt}\ \isavar{sR}\ \isavar{E}\ \isavar{ar}\ \isavar{lv}\ \isavar{ante}\ {\isasymand}\ \isaconst{sri{\isacharunderscore}{\kern0pt}host{\isacharunderscore}{\kern0pt}axioms}\ \isavar{E}\ \isavar{X}}%
}%
\SNIP{SIGA-Paper-Statements:thm:sri-host-axioms-def-0}{%
\isakeywordONE{thm}\isamarkupfalse%
\ sri{\isacharunderscore}{\kern0pt}host{\isacharunderscore}{\kern0pt}axioms{\isacharunderscore}{\kern0pt}def%
\isanewline%
}%
\SNIP{SIGA-Paper-Statements:thm:sri-host-axioms-def-1}{%
\isa{\isaconst{sri{\isacharunderscore}{\kern0pt}host{\isacharunderscore}{\kern0pt}axioms}\ \isavar{E}\ \isavar{X}\ {\isasymequiv}\ {\isacharparenleft}{\kern0pt}{\isasymforall}\isabound{P}\ \isabound{P{\isacharprime}{\kern0pt}}\ \isabound{{\isasymGamma}}\ \isabound{c}{\isachardot}{\kern0pt}\ \isaconst{set}\ \isabound{P}\ {\isasymsubseteq}\ \isaconst{set}\ \isabound{P{\isacharprime}{\kern0pt}}\ {\isasymlongrightarrow}\ \isavar{X}\ \isabound{P}\ \isabound{{\isasymGamma}}\ \isabound{c}\ {\isasymlongrightarrow}\ \isavar{X}\ \isabound{P{\isacharprime}{\kern0pt}}\ \isabound{{\isasymGamma}}\ \isabound{c}{\isacharparenright}{\kern0pt}\ {\isasymand}\ {\isacharparenleft}{\kern0pt}{\isasymforall}\isabound{P}\ \isabound{{\isasymGamma}}\ \isabound{c}{\isachardot}{\kern0pt}\ {\isacharparenleft}{\kern0pt}{\isasymforall}\isabound{{\isasymGamma}{\isacharprime}{\kern0pt}}\ \isabound{c{\isacharprime}{\kern0pt}}{\isachardot}{\kern0pt}\ \isabound{P}\ {\isasymC}{\isasymlbrakk}\isabound{{\isasymGamma}{\isacharprime}{\kern0pt}}\ {\isasymturnstile}\ \isabound{c{\isacharprime}{\kern0pt}}{\isasymrbrakk}\ {\isasymlongrightarrow}\ \isaconst{gigc{\isachardot}{\kern0pt}wftx}\ \isavar{E}\ \isabound{c{\isacharprime}{\kern0pt}}{\isacharparenright}{\kern0pt}\ {\isasymlongrightarrow}\ \isavar{X}\ \isabound{P}\ \isabound{{\isasymGamma}}\ \isabound{c}\ {\isasymlongrightarrow}\ \isaconst{gigc{\isachardot}{\kern0pt}wftx}\ \isavar{E}\ \isabound{c}{\isacharparenright}{\kern0pt}}%
}%
\SNIP{SIGA-Paper-Statements:thm:sri-host0-def-0}{%
\isakeywordONE{thm}\isamarkupfalse%
\ sri{\isacharunderscore}{\kern0pt}host{\isadigit{0}}{\isacharunderscore}{\kern0pt}def%
\isanewline%
}%
\SNIP{SIGA-Paper-Statements:thm:sri-host0-def-1}{%
\isa{\isaconst{sri{\isacharunderscore}{\kern0pt}host{\isadigit{0}}}\ \isavar{slt}\ \isavar{sR}\ \isavar{E}\ \isavar{ar}\ \isavar{lv}\ \isavar{ante}\ \isavar{X}\ {\isasymequiv}\ \isaconst{sri{\isacharunderscore}{\kern0pt}host}\ \isavar{slt}\ \isavar{sR}\ \isavar{E}\ \isavar{ar}\ \isavar{lv}\ \isavar{ante}\ \isavar{X}}%
}%
\SNIP{SIGA-Paper-Statements:context:sri-host-0}{%
\isakeywordONE{context}\isamarkupfalse%
\ sri{\isacharunderscore}{\kern0pt}host%
}%
\SNIP{SIGA-Paper-Statements:thm:sri-derives-def-0}{%
\isakeywordONE{thm}\isamarkupfalse%
\ sri{\isacharunderscore}{\kern0pt}derives{\isacharunderscore}{\kern0pt}def%
\isanewline%
}%
\SNIP{SIGA-Paper-Statements:thm:sri-derives-def-1}{%
\isa{\isaconst{sri{\isacharunderscore}{\kern0pt}derives}\ \isavar{P}\ \isavar{{\isasymGamma}}\ \isavar{c}\ {\isacharequal}{\kern0pt}\ {\isacharparenleft}{\kern0pt}\isavar{P}\ {\isasymD}{\isasymlbrakk}\isavar{{\isasymGamma}}\ {\isasymturnstile}\ \isavar{c}{\isasymrbrakk}\ {\isasymor}\ \isaconst{sri{\isacharunderscore}{\kern0pt}wrows}\ \isavar{P}\ \isavar{{\isasymGamma}}\ \isavar{c}\ {\isasymor}\ \isaconst{sri{\isacharunderscore}{\kern0pt}nind}\ \isavar{P}\ \isavar{{\isasymGamma}}\ \isavar{c}\ {\isasymor}\ \isaconst{sri{\isacharunderscore}{\kern0pt}IB}\ \isafree{bnd}\ \isavar{P}\ \isavar{{\isasymGamma}}\ \isavar{c}\ {\isasymor}\ \isaconst{sri{\isacharunderscore}{\kern0pt}E}\ \isavar{P}\ \isavar{{\isasymGamma}}\ \isavar{c}\ {\isasymor}\ \isafree{X}\ \isavar{P}\ \isavar{{\isasymGamma}}\ \isavar{c}{\isacharparenright}{\kern0pt}}%
}%
\SNIP{SIGA-Paper-Statements:context:rga+2-0}{%
\isakeywordONE{context}\isamarkupfalse%
\ rga%
}%
\SNIP{SIGA-Paper-Statements:thm:sgf-asub-def-0}{%
\isakeywordONE{thm}\isamarkupfalse%
\ sgf{\isacharunderscore}{\kern0pt}asub{\isacharunderscore}{\kern0pt}def%
\isanewline%
}%
\SNIP{SIGA-Paper-Statements:thm:sgf-asub-def-1}{%
\isa{\isaconst{sgf{\isacharunderscore}{\kern0pt}asub}\ \isavar{Q}\ \isavar{{\isasymPhi}}\ {\isasymequiv}\ \isaconst{subf{\isacharunderscore}{\kern0pt}lift}\ {\isadigit{0}}\ {\isadigit{1}}\ {\isacharparenleft}{\kern0pt}\isaconst{case{\isacharunderscore}{\kern0pt}nat}\ \isavar{Q}\ \isaconst{trmVar}{\isacharparenright}{\kern0pt}\ {\isasymdownharpoonleft}\ \isavar{{\isasymPhi}}}%
}%
\SNIP{SIGA-Paper-Statements:thm:sgf-Gfix-def-0}{%
\isakeywordONE{thm}\isamarkupfalse%
\ sgf{\isacharunderscore}{\kern0pt}Gfix{\isacharunderscore}{\kern0pt}def%
\isanewline%
}%
\SNIP{SIGA-Paper-Statements:thm:sgf-Gfix-def-1}{%
\isa{\isaconst{sgf{\isacharunderscore}{\kern0pt}Gfix}\ \isavar{{\isasymPhi}}\ {\isasymequiv}\ \isaconst{trmFix}\ {\isacharparenleft}{\kern0pt}\isactrlbold {\isasymlambda}{\isacharparenleft}{\kern0pt}\isactrlbold {\isasymlambda}\isavar{{\isasymPhi}}{\isacharparenright}{\kern0pt}{\isacharparenright}{\kern0pt}}%
}%
\SNIP{SIGA-Paper-Statements:thm:sgf-slot-var-0}{%
\isakeywordONE{thm}\isamarkupfalse%
\ sgf{\isacharunderscore}{\kern0pt}slot{\isacharunderscore}{\kern0pt}var%
\isanewline%
}%
\SNIP{SIGA-Paper-Statements:thm:sgf-slot-var-1}{%
\isa{\isavar{j}\ {\isacharless}{\kern0pt}\ \isavar{k}\ {\isasymLongrightarrow}\ \isaconst{sgf{\isacharunderscore}{\kern0pt}slot}\ \isavar{k}\ {\isacharparenleft}{\kern0pt}\isaconst{trmVar}\ \isavar{j}{\isacharparenright}{\kern0pt}}%
}%
\SNIP{SIGA-Paper-Statements:thm:sgf-slot-0-0}{%
\isakeywordONE{thm}\isamarkupfalse%
\ sgf{\isacharunderscore}{\kern0pt}slot{\isacharunderscore}{\kern0pt}{\isadigit{0}}%
\isanewline%
}%
\SNIP{SIGA-Paper-Statements:thm:sgf-slot-0-1}{%
\isa{\isaconst{sgf{\isacharunderscore}{\kern0pt}slot}\ \isavar{k}\ \isactrlbold {\isadigit{0}}}%
}%
\SNIP{SIGA-Paper-Statements:thm:sgf-slot-S-0}{%
\isakeywordONE{thm}\isamarkupfalse%
\ sgf{\isacharunderscore}{\kern0pt}slot{\isacharunderscore}{\kern0pt}S%
\isanewline%
}%
\SNIP{SIGA-Paper-Statements:thm:sgf-slot-S-1}{%
\isa{\isaconst{sgf{\isacharunderscore}{\kern0pt}slot}\ \isavar{k}\ \isavar{u}\ {\isasymLongrightarrow}\ \isaconst{sgf{\isacharunderscore}{\kern0pt}slot}\ \isavar{k}\ {\isacharparenleft}{\kern0pt}\isactrlbold S\ \isavar{u}{\isacharparenright}{\kern0pt}}%
}%
\SNIP{SIGA-Paper-Statements:context:sri-tab+1-0}{%
\isakeywordONE{context}\isamarkupfalse%
\ sri{\isacharunderscore}{\kern0pt}tab%
}%
\SNIP{SIGA-Paper-Statements:thm:sgf-gfixI-0}{%
\isakeywordONE{thm}\isamarkupfalse%
\ sgf{\isacharunderscore}{\kern0pt}gfixI%
\isanewline%
}%
\SNIP{SIGA-Paper-Statements:thm:sgf-gfixI-1}{%
\isa{{\isasymlbrakk}\isaconst{sgf{\isacharunderscore}{\kern0pt}pos}\ {\isadigit{1}}\ \isavar{{\isasymPhi}}{\isacharsemicolon}{\kern0pt}\ \isavar{P}\ {\isasymC}{\isasymlbrakk}\isavar{{\isasymGamma}}\ {\isasymturnstile}\ \isaconst{sgf{\isacharunderscore}{\kern0pt}Gfix}\ \isavar{{\isasymPhi}}\ \isactrlbold {\isasymcdot}\ \isavar{x}{\isasymrbrakk}{\isacharsemicolon}{\kern0pt}\ \isavar{P}\ {\isasymC}{\isasymlbrakk}\isaconst{trmVar}\ \isavar{i}\ \isactrlbold N\ {\isasymtriangleright}\ \isaconst{bsub}\ {\isacharparenleft}{\kern0pt}\isaconst{trmVar}\ \isavar{i}{\isacharparenright}{\kern0pt}\ {\isacharparenleft}{\kern0pt}\isaconst{sgf{\isacharunderscore}{\kern0pt}asub}\ {\isacharparenleft}{\kern0pt}\isactrlbold {\isasymlambda}\isavar{c}{\isacharparenright}{\kern0pt}\ \isavar{{\isasymPhi}}{\isacharparenright}{\kern0pt}\ {\isasymtriangleright}\ \isavar{{\isasymGamma}}\ {\isasymturnstile}\ \isaconst{bsub}\ {\isacharparenleft}{\kern0pt}\isaconst{trmVar}\ \isavar{i}{\isacharparenright}{\kern0pt}\ \isavar{c}{\isasymrbrakk}{\isacharsemicolon}{\kern0pt}\ \isavar{P}\ {\isasymC}{\isasymlbrakk}\isavar{{\isasymGamma}}\ {\isasymturnstile}\ \isavar{x}\ \isactrlbold N{\isasymrbrakk}{\isacharsemicolon}{\kern0pt}\ \isaconst{wftx}\ \isafree{E}\ \isavar{{\isasymPhi}}{\isacharsemicolon}{\kern0pt}\ \isaconst{wftx}\ \isafree{E}\ \isavar{c}{\isacharsemicolon}{\kern0pt}\ {\isasymnot}\ \isaconst{free}\ \isavar{i}\ \isavar{{\isasymGamma}}{\isacharsemicolon}{\kern0pt}\ {\isasymnot}\ \isaconst{free}\ \isavar{i}\ {\isacharparenleft}{\kern0pt}\isactrlbold {\isasymlambda}\isavar{c}{\isacharparenright}{\kern0pt}{\isacharsemicolon}{\kern0pt}\ {\isasymnot}\ \isaconst{free}\ \isavar{i}\ {\isacharparenleft}{\kern0pt}\isactrlbold {\isasymlambda}{\isacharparenleft}{\kern0pt}\isactrlbold {\isasymlambda}\isavar{{\isasymPhi}}{\isacharparenright}{\kern0pt}{\isacharparenright}{\kern0pt}{\isasymrbrakk}\ {\isasymLongrightarrow}\ \isaconst{sgf{\isacharunderscore}{\kern0pt}gfix}\ \isavar{P}\ \isavar{{\isasymGamma}}\ {\isacharparenleft}{\kern0pt}\isaconst{bsub}\ \isavar{x}\ \isavar{c}{\isacharparenright}{\kern0pt}}%
}%
\SNIP{SIGA-Paper-Statements:thm:sgf-pos-nf-0}{%
\isakeywordONE{thm}\isamarkupfalse%
\ sgf{\isacharunderscore}{\kern0pt}pos{\isacharunderscore}{\kern0pt}nf%
\isanewline%
}%
\SNIP{SIGA-Paper-Statements:thm:sgf-pos-nf-1}{%
\isa{{\isasymnot}\ \isaconst{free}\ \isavar{k}\ \isavar{t}\ {\isasymLongrightarrow}\ \isaconst{sgf{\isacharunderscore}{\kern0pt}pos}\ \isavar{k}\ \isavar{t}}%
}%
\SNIP{SIGA-Paper-Statements:thm:sgf-pos-app-0}{%
\isakeywordONE{thm}\isamarkupfalse%
\ sgf{\isacharunderscore}{\kern0pt}pos{\isacharunderscore}{\kern0pt}app%
\isanewline%
}%
\SNIP{SIGA-Paper-Statements:thm:sgf-pos-app-1}{%
\isa{\isaconst{sgf{\isacharunderscore}{\kern0pt}slot}\ \isavar{k}\ \isavar{u}\ {\isasymLongrightarrow}\ \isaconst{sgf{\isacharunderscore}{\kern0pt}pos}\ \isavar{k}\ {\isacharparenleft}{\kern0pt}\isaconst{trmVar}\ \isavar{k}\ \isactrlbold {\isasymcdot}\ \isavar{u}{\isacharparenright}{\kern0pt}}%
}%
\SNIP{SIGA-Paper-Statements:thm:sgf-pos-or-0}{%
\isakeywordONE{thm}\isamarkupfalse%
\ sgf{\isacharunderscore}{\kern0pt}pos{\isacharunderscore}{\kern0pt}or%
\isanewline%
}%
\SNIP{SIGA-Paper-Statements:thm:sgf-pos-or-1}{%
\isa{{\isasymlbrakk}\isaconst{sgf{\isacharunderscore}{\kern0pt}pos}\ \isavar{k}\ \isavar{a}{\isacharsemicolon}{\kern0pt}\ \isaconst{sgf{\isacharunderscore}{\kern0pt}pos}\ \isavar{k}\ \isavar{b}{\isasymrbrakk}\ {\isasymLongrightarrow}\ \isaconst{sgf{\isacharunderscore}{\kern0pt}pos}\ \isavar{k}\ {\isacharparenleft}{\kern0pt}\isavar{a}\ \isactrlbold {\isasymor}\ \isavar{b}{\isacharparenright}{\kern0pt}}%
}%
\SNIP{SIGA-Paper-Statements:thm:sgf-pos-not-0}{%
\isakeywordONE{thm}\isamarkupfalse%
\ sgf{\isacharunderscore}{\kern0pt}pos{\isacharunderscore}{\kern0pt}not%
\isanewline%
}%
\SNIP{SIGA-Paper-Statements:thm:sgf-pos-not-1}{%
\isa{\isaconst{sgf{\isacharunderscore}{\kern0pt}neg}\ \isavar{k}\ \isavar{a}\ {\isasymLongrightarrow}\ \isaconst{sgf{\isacharunderscore}{\kern0pt}pos}\ \isavar{k}\ {\isacharparenleft}{\kern0pt}\isactrlbold {\isasymnot}\isavar{a}{\isacharparenright}{\kern0pt}}%
}%
\SNIP{SIGA-Paper-Statements:thm:sgf-pos-all-0}{%
\isakeywordONE{thm}\isamarkupfalse%
\ sgf{\isacharunderscore}{\kern0pt}pos{\isacharunderscore}{\kern0pt}all%
\isanewline%
}%
\SNIP{SIGA-Paper-Statements:thm:sgf-pos-all-1}{%
\isa{\isaconst{sgf{\isacharunderscore}{\kern0pt}pos}\ {\isacharparenleft}{\kern0pt}\isaconst{Suc}\ \isavar{k}{\isacharparenright}{\kern0pt}\ \isavar{b}\ {\isasymLongrightarrow}\ \isaconst{sgf{\isacharunderscore}{\kern0pt}pos}\ \isavar{k}\ {\isacharparenleft}{\kern0pt}\isactrlbold A\ \isactrlbold {\isasymcdot}\ {\isacharparenleft}{\kern0pt}\isactrlbold {\isasymlambda}\isavar{b}{\isacharparenright}{\kern0pt}{\isacharparenright}{\kern0pt}}%
}%
\SNIP{SIGA-Paper-Statements:thm:sgf-pos-ri-0}{%
\isakeywordONE{thm}\isamarkupfalse%
\ sgf{\isacharunderscore}{\kern0pt}pos{\isacharunderscore}{\kern0pt}ri%
\isanewline%
}%
\SNIP{SIGA-Paper-Statements:thm:sgf-pos-ri-1}{%
\isa{{\isasymlbrakk}\isavar{k{\isadigit{0}}{\isachardot}{\kern0pt}{\isadigit{0}}}\ {\isasymin}\ \isafree{E}{\isacharsemicolon}{\kern0pt}\ \isaconst{length}\ \isavar{ts}\ {\isacharequal}{\kern0pt}\ \isafree{ar}\ \isavar{k{\isadigit{0}}{\isachardot}{\kern0pt}{\isadigit{0}}}{\isacharsemicolon}{\kern0pt}\ {\isasymforall}\isabound{t}{\isasymin}\isaconst{set}\ \isavar{ts}{\isachardot}{\kern0pt}\ \isaconst{sgf{\isacharunderscore}{\kern0pt}slot}\ \isavar{k}\ \isabound{t}{\isacharsemicolon}{\kern0pt}\ \isaconst{sgf{\isacharunderscore}{\kern0pt}pos}\ \isavar{k}\ \isavar{b}{\isasymrbrakk}\ {\isasymLongrightarrow}\ \isaconst{sgf{\isacharunderscore}{\kern0pt}pos}\ \isavar{k}\ {\isacharparenleft}{\kern0pt}\isaconst{sri{\isacharunderscore}{\kern0pt}F}\ \isavar{k{\isadigit{0}}{\isachardot}{\kern0pt}{\isadigit{0}}}\ \isavar{ts}\ \isavar{b}{\isacharparenright}{\kern0pt}}%
}%
\SNIP{SIGA-Paper-Statements:thm:sgf-neg-nf-0}{%
\isakeywordONE{thm}\isamarkupfalse%
\ sgf{\isacharunderscore}{\kern0pt}neg{\isacharunderscore}{\kern0pt}nf%
\isanewline%
}%
\SNIP{SIGA-Paper-Statements:thm:sgf-neg-nf-1}{%
\isa{{\isasymnot}\ \isaconst{free}\ \isavar{k}\ \isavar{t}\ {\isasymLongrightarrow}\ \isaconst{sgf{\isacharunderscore}{\kern0pt}neg}\ \isavar{k}\ \isavar{t}}%
}%
\SNIP{SIGA-Paper-Statements:thm:sgf-neg-or-0}{%
\isakeywordONE{thm}\isamarkupfalse%
\ sgf{\isacharunderscore}{\kern0pt}neg{\isacharunderscore}{\kern0pt}or%
\isanewline%
}%
\SNIP{SIGA-Paper-Statements:thm:sgf-neg-or-1}{%
\isa{{\isasymlbrakk}\isaconst{sgf{\isacharunderscore}{\kern0pt}neg}\ \isavar{k}\ \isavar{a}{\isacharsemicolon}{\kern0pt}\ \isaconst{sgf{\isacharunderscore}{\kern0pt}neg}\ \isavar{k}\ \isavar{b}{\isasymrbrakk}\ {\isasymLongrightarrow}\ \isaconst{sgf{\isacharunderscore}{\kern0pt}neg}\ \isavar{k}\ {\isacharparenleft}{\kern0pt}\isavar{a}\ \isactrlbold {\isasymor}\ \isavar{b}{\isacharparenright}{\kern0pt}}%
}%
\SNIP{SIGA-Paper-Statements:thm:sgf-neg-not-0}{%
\isakeywordONE{thm}\isamarkupfalse%
\ sgf{\isacharunderscore}{\kern0pt}neg{\isacharunderscore}{\kern0pt}not%
\isanewline%
}%
\SNIP{SIGA-Paper-Statements:thm:sgf-neg-not-1}{%
\isa{\isaconst{sgf{\isacharunderscore}{\kern0pt}pos}\ \isavar{k}\ \isavar{a}\ {\isasymLongrightarrow}\ \isaconst{sgf{\isacharunderscore}{\kern0pt}neg}\ \isavar{k}\ {\isacharparenleft}{\kern0pt}\isactrlbold {\isasymnot}\isavar{a}{\isacharparenright}{\kern0pt}}%
}%
\SNIP{SIGA-Paper-Statements:thm:sgf-neg-all-0}{%
\isakeywordONE{thm}\isamarkupfalse%
\ sgf{\isacharunderscore}{\kern0pt}neg{\isacharunderscore}{\kern0pt}all%
\isanewline%
}%
\SNIP{SIGA-Paper-Statements:thm:sgf-neg-all-1}{%
\isa{\isaconst{sgf{\isacharunderscore}{\kern0pt}neg}\ {\isacharparenleft}{\kern0pt}\isaconst{Suc}\ \isavar{k}{\isacharparenright}{\kern0pt}\ \isavar{b}\ {\isasymLongrightarrow}\ \isaconst{sgf{\isacharunderscore}{\kern0pt}neg}\ \isavar{k}\ {\isacharparenleft}{\kern0pt}\isactrlbold A\ \isactrlbold {\isasymcdot}\ {\isacharparenleft}{\kern0pt}\isactrlbold {\isasymlambda}\isavar{b}{\isacharparenright}{\kern0pt}{\isacharparenright}{\kern0pt}}%
}%
\SNIP{SIGA-Paper-Statements:thm:sgf-host-def-0}{%
\isakeywordONE{thm}\isamarkupfalse%
\ sgf{\isacharunderscore}{\kern0pt}host{\isacharunderscore}{\kern0pt}def%
\isanewline%
}%
\SNIP{SIGA-Paper-Statements:thm:sgf-host-def-1}{%
\isa{\isaconst{sgf{\isacharunderscore}{\kern0pt}host}\ \isavar{slt}\ \isavar{sR}\ \isavar{E}\ \isavar{ar}\ \isavar{lv}\ \isavar{ante}\ {\isasymequiv}\ \isaconst{sri{\isacharunderscore}{\kern0pt}tab}\ \isavar{slt}\ \isavar{sR}\ \isavar{E}\ \isavar{ar}\ \isavar{lv}\ \isavar{ante}}%
}%
\SNIP{SIGA-Paper-Statements:thm:sgf-host0-def-0}{%
\isakeywordONE{thm}\isamarkupfalse%
\ sgf{\isacharunderscore}{\kern0pt}host{\isadigit{0}}{\isacharunderscore}{\kern0pt}def%
\isanewline%
}%
\SNIP{SIGA-Paper-Statements:thm:sgf-host0-def-1}{%
\isa{\isaconst{sgf{\isacharunderscore}{\kern0pt}host{\isadigit{0}}}\ \isavar{slt}\ \isavar{sR}\ \isavar{E}\ \isavar{ar}\ \isavar{lv}\ \isavar{ante}\ {\isasymequiv}\ \isaconst{sgf{\isacharunderscore}{\kern0pt}host}\ \isavar{slt}\ \isavar{sR}\ \isavar{E}\ \isavar{ar}\ \isavar{lv}\ \isavar{ante}}%
}%
\SNIP{SIGA-Paper-Statements:context:rga+3-0}{%
\isakeywordONE{context}\isamarkupfalse%
\ rga%
}%
\SNIP{SIGA-Paper-Statements:thm:sgv-ante-def-0}{%
\isakeywordONE{thm}\isamarkupfalse%
\ sgv{\isacharunderscore}{\kern0pt}ante{\isacharunderscore}{\kern0pt}def%
\isanewline%
}%
\SNIP{SIGA-Paper-Statements:thm:sgv-ante-def-1}{%
\isa{\isaconst{sgv{\isacharunderscore}{\kern0pt}ante}\ \isavar{k}\ \isavar{ts}\ {\isasymequiv}\ \isaconst{vAcc}\ \isactrlbold {\isasymcdot}\ \isaconst{hd}\ \isavar{ts}}%
}%
\SNIP{SIGA-Paper-Statements:thm:vAcc-def-0}{%
\isakeywordONE{thm}\isamarkupfalse%
\ vAcc{\isacharunderscore}{\kern0pt}def%
\isanewline%
}%
\SNIP{SIGA-Paper-Statements:thm:vAcc-def-1}{%
\isa{\isaconst{vAcc}\ {\isasymequiv}\ \isaconst{trmAcc}\ \isaconst{vOp}}%
}%
\SNIP{SIGA-Paper-Statements:thm:sgv-exG-def-0}{%
\isakeywordONE{thm}\isamarkupfalse%
\ sgv{\isacharunderscore}{\kern0pt}exG{\isacharunderscore}{\kern0pt}def%
\isanewline%
}%
\SNIP{SIGA-Paper-Statements:thm:sgv-exG-def-1}{%
\isa{\isaconst{sgv{\isacharunderscore}{\kern0pt}exG}\ \isavar{slt}\ \isavar{sR}\ \isavar{E}\ \isavar{ar}\ \isavar{lv}\ \isavar{ante}\ \isavar{X}\ \isavar{kV}\ {\isasymequiv}\ \isaconst{sgf{\isacharunderscore}{\kern0pt}hostG{\isadigit{0}}}\ \isavar{slt}\ \isavar{sR}\ \isavar{E}\ \isavar{ar}\ \isavar{lv}\ \isavar{ante}\ \isavar{X}\ {\isasymand}\ \isaconst{sgv{\isacharunderscore}{\kern0pt}exG{\isacharunderscore}{\kern0pt}axioms}\ \isavar{E}\ \isavar{ar}\ \isavar{ante}\ \isavar{kV}}%
}%
\SNIP{SIGA-Paper-Statements:thm:sgv-exG-axioms-def-0}{%
\isakeywordONE{thm}\isamarkupfalse%
\ sgv{\isacharunderscore}{\kern0pt}exG{\isacharunderscore}{\kern0pt}axioms{\isacharunderscore}{\kern0pt}def%
\isanewline%
}%
\SNIP{SIGA-Paper-Statements:thm:sgv-exG-axioms-def-1}{%
\isa{\isaconst{sgv{\isacharunderscore}{\kern0pt}exG{\isacharunderscore}{\kern0pt}axioms}\ \isavar{E}\ \isavar{ar}\ \isavar{ante}\ \isavar{kV}\ {\isasymequiv}\ \isavar{kV}\ {\isasymin}\ \isavar{E}\ {\isasymand}\ \isavar{ar}\ \isavar{kV}\ {\isacharequal}{\kern0pt}\ {\isadigit{1}}\ {\isasymand}\ {\isacharparenleft}{\kern0pt}{\isasymforall}\isabound{d}{\isachardot}{\kern0pt}\ \isavar{ante}\ \isavar{kV}\ {\isacharbrackleft}{\kern0pt}\isabound{d}{\isacharbrackright}{\kern0pt}\ {\isacharequal}{\kern0pt}\ \isaconst{gigc{\isachardot}{\kern0pt}trmApp}\ \isaconst{rga{\isachardot}{\kern0pt}vAcc}\ \isabound{d}{\isacharparenright}{\kern0pt}}%
}%
\SNIP{SIGA-Paper-Statements:thm:sgv-ex-def-0}{%
\isakeywordONE{thm}\isamarkupfalse%
\ sgv{\isacharunderscore}{\kern0pt}ex{\isacharunderscore}{\kern0pt}def%
\isanewline%
}%
\SNIP{SIGA-Paper-Statements:thm:sgv-ex-def-1}{%
\isa{\isaconst{sgv{\isacharunderscore}{\kern0pt}ex}\ \isavar{slt}\ \isavar{sR}\ \isavar{E}\ \isavar{ar}\ \isavar{lv}\ \isavar{ante}\ \isavar{kV}\ {\isasymequiv}\ \isaconst{sgf{\isacharunderscore}{\kern0pt}host{\isadigit{0}}}\ \isavar{slt}\ \isavar{sR}\ \isavar{E}\ \isavar{ar}\ \isavar{lv}\ \isavar{ante}\ {\isasymand}\ \isaconst{sgv{\isacharunderscore}{\kern0pt}ex{\isacharunderscore}{\kern0pt}axioms}\ \isavar{E}\ \isavar{ar}\ \isavar{ante}\ \isavar{kV}}%
}%
\SNIP{SIGA-Paper-Statements:thm:sgv-ex-axioms-def-0}{%
\isakeywordONE{thm}\isamarkupfalse%
\ sgv{\isacharunderscore}{\kern0pt}ex{\isacharunderscore}{\kern0pt}axioms{\isacharunderscore}{\kern0pt}def%
\isanewline%
}%
\SNIP{SIGA-Paper-Statements:thm:sgv-ex-axioms-def-1}{%
\isa{\isaconst{sgv{\isacharunderscore}{\kern0pt}ex{\isacharunderscore}{\kern0pt}axioms}\ \isavar{E}\ \isavar{ar}\ \isavar{ante}\ \isavar{kV}\ {\isasymequiv}\ \isavar{kV}\ {\isasymin}\ \isavar{E}\ {\isasymand}\ \isavar{ar}\ \isavar{kV}\ {\isacharequal}{\kern0pt}\ {\isadigit{1}}\ {\isasymand}\ {\isacharparenleft}{\kern0pt}{\isasymforall}\isabound{d}{\isachardot}{\kern0pt}\ \isavar{ante}\ \isavar{kV}\ {\isacharbrackleft}{\kern0pt}\isabound{d}{\isacharbrackright}{\kern0pt}\ {\isacharequal}{\kern0pt}\ \isaconst{gigc{\isachardot}{\kern0pt}trmApp}\ \isaconst{rga{\isachardot}{\kern0pt}vAcc}\ \isabound{d}{\isacharparenright}{\kern0pt}}%
}%
\SNIP{SIGA-Paper-Statements:context:sri-host+1-0}{%
\isakeywordONE{context}\isamarkupfalse%
\ sri{\isacharunderscore}{\kern0pt}host%
}%
\SNIP{SIGA-Paper-Statements:thm:rkh-I-0}{%
\isakeywordONE{thm}\isamarkupfalse%
\ rkh{\isacharunderscore}{\kern0pt}I%
\isanewline%
}%
\SNIP{SIGA-Paper-Statements:thm:rkh-I-1}{%
\isa{{\isasymlbrakk}\isavar{k}\ {\isasymin}\ \isafree{E}{\isacharsemicolon}{\kern0pt}\ \isavar{Kp}\ \isavar{k}{\isasymrbrakk}\ {\isasymLongrightarrow}\ \isaconst{rkh}\ \isavar{L}\ \isavar{Kp}\ {\isacharparenleft}{\kern0pt}\isaconst{Suc}\ \isavar{s}{\isacharparenright}{\kern0pt}\ {\isacharparenleft}{\kern0pt}\isaconst{sri{\isacharunderscore}{\kern0pt}c}\ \isavar{k}{\isacharparenright}{\kern0pt}\ {\isacharparenleft}{\kern0pt}\isaconst{rkhI}\ \isavar{k}\ {\isacharbrackleft}{\kern0pt}{\isacharbrackright}{\kern0pt}{\isacharparenright}{\kern0pt}}%
}%
\SNIP{SIGA-Paper-Statements:thm:rkh-Iapp-0}{%
\isakeywordONE{thm}\isamarkupfalse%
\ rkh{\isacharunderscore}{\kern0pt}Iapp%
\isanewline%
}%
\SNIP{SIGA-Paper-Statements:thm:rkh-Iapp-1}{%
\isa{{\isasymlbrakk}\isaconst{rkh}\ \isavar{L}\ \isavar{Kp}\ \isavar{s}\ \isavar{t}\ {\isacharparenleft}{\kern0pt}\isaconst{rkhI}\ \isavar{k}\ \isavar{ts}{\isacharparenright}{\kern0pt}{\isacharsemicolon}{\kern0pt}\ \isaconst{length}\ \isavar{ts}\ {\isacharless}{\kern0pt}\ \isafree{ar}\ \isavar{k}{\isasymrbrakk}\ {\isasymLongrightarrow}\ \isaconst{rkh}\ \isavar{L}\ \isavar{Kp}\ {\isacharparenleft}{\kern0pt}\isaconst{Suc}\ \isavar{s}{\isacharparenright}{\kern0pt}\ {\isacharparenleft}{\kern0pt}\isavar{t}\ \isactrlbold {\isasymcdot}\ \isavar{u}{\isacharparenright}{\kern0pt}\ {\isacharparenleft}{\kern0pt}\isaconst{rkhI}\ \isavar{k}\ {\isacharparenleft}{\kern0pt}\isavar{ts}\ {\isacharat}{\kern0pt}\ {\isacharbrackleft}{\kern0pt}\isavar{u}{\isacharbrackright}{\kern0pt}{\isacharparenright}{\kern0pt}{\isacharparenright}{\kern0pt}}%
}%
\SNIP{SIGA-Paper-Statements:thm:rko-riT-0}{%
\isakeywordONE{thm}\isamarkupfalse%
\ rko{\isacharunderscore}{\kern0pt}riT%
\isanewline%
}%
\SNIP{SIGA-Paper-Statements:thm:rko-riT-1}{%
\isa{{\isasymlbrakk}\isaconst{rkh}\ \isavar{L}\ \isavar{Kp}\ \isavar{s}\ \isavar{t}\ {\isacharparenleft}{\kern0pt}\isaconst{rkhI}\ \isavar{k}\ \isavar{ts}{\isacharparenright}{\kern0pt}{\isacharsemicolon}{\kern0pt}\ \isaconst{length}\ \isavar{ts}\ {\isacharequal}{\kern0pt}\ \isafree{ar}\ \isavar{k}{\isacharsemicolon}{\kern0pt}\ \isaconst{length}\ \isavar{ns}\ {\isacharequal}{\kern0pt}\ \isafree{ar}\ \isavar{k}{\isacharsemicolon}{\kern0pt}\ {\isasymforall}\isabound{i}{\isacharless}{\kern0pt}\isafree{ar}\ \isavar{k}{\isachardot}{\kern0pt}\ \isaconst{rko}\ \isavar{L}\ \isavar{Kp}\ \isavar{s}\ {\isacharparenleft}{\kern0pt}\isavar{ts}\ {\isacharbang}{\kern0pt}\ \isabound{i}{\isacharparenright}{\kern0pt}\ {\isacharparenleft}{\kern0pt}\isavar{ns}\ {\isacharbang}{\kern0pt}\ \isabound{i}{\isacharparenright}{\kern0pt}{\isacharsemicolon}{\kern0pt}\ {\isasymlbrace}\isavar{P}{\isasymrbrace}\ {\isasymle}\ \isavar{s}{\isacharsemicolon}{\kern0pt}\ \isavar{P}\ {\isasymP}{\isasymlbrakk}{\isacharbraceleft}{\kern0pt}{\isacharbar}{\kern0pt}\isafree{ante}\ \isavar{k}\ {\isacharparenleft}{\kern0pt}\isaconst{map}\ \isaconst{trm{\isacharunderscore}{\kern0pt}num}\ \isavar{ns}{\isacharparenright}{\kern0pt}{\isacharbar}{\kern0pt}{\isacharbraceright}{\kern0pt}\ {\isasymturnstile}\ \isavar{b}{\isasymrbrakk}{\isacharsemicolon}{\kern0pt}\ \isavar{L}\ {\isacharparenleft}{\kern0pt}\isafree{lv}\ \isavar{k}{\isacharparenright}{\kern0pt}\ {\isacharparenleft}{\kern0pt}\isafree{ante}\ \isavar{k}\ {\isacharparenleft}{\kern0pt}\isaconst{map}\ \isaconst{trm{\isacharunderscore}{\kern0pt}num}\ \isavar{ns}{\isacharparenright}{\kern0pt}{\isacharparenright}{\kern0pt}\ {\isasymlongrightarrow}\ {\isacharparenleft}{\kern0pt}{\isasymexists}\isabound{s{\isacharprime}{\kern0pt}}{\isachardot}{\kern0pt}\ \isaconst{rko}\ \isavar{L}\ \isavar{Kp}\ \isabound{s{\isacharprime}{\kern0pt}}\ \isavar{b}\ {\isasymlbrace}\isaconst{True}{\isasymrbrace}{\isacharparenright}{\kern0pt}{\isasymrbrakk}\ {\isasymLongrightarrow}\ \isaconst{rko}\ \isavar{L}\ \isavar{Kp}\ {\isacharparenleft}{\kern0pt}\isaconst{Suc}\ \isavar{s}{\isacharparenright}{\kern0pt}\ {\isacharparenleft}{\kern0pt}\isavar{t}\ \isactrlbold {\isasymcdot}\ \isavar{b}{\isacharparenright}{\kern0pt}\ {\isasymlbrace}\isaconst{True}{\isasymrbrace}}%
}%
\SNIP{SIGA-Paper-Statements:thm:sri-T-def-0}{%
\isakeywordONE{thm}\isamarkupfalse%
\ sri{\isacharunderscore}{\kern0pt}T{\isacharunderscore}{\kern0pt}def%
\isanewline%
}%
\SNIP{SIGA-Paper-Statements:thm:sri-T-def-1}{%
\isa{\isaconst{sri{\isacharunderscore}{\kern0pt}T}\ {\isacharequal}{\kern0pt}\ \isaconst{wfrec}\ \isaconst{sri{\isacharunderscore}{\kern0pt}lex}\ \isaconst{sri{\isacharunderscore}{\kern0pt}TF}}%
}%
\SNIP{SIGA-Paper-Statements:thm:sri-L-def-0}{%
\isakeywordONE{thm}\isamarkupfalse%
\ sri{\isacharunderscore}{\kern0pt}L{\isacharunderscore}{\kern0pt}def%
\isanewline%
}%
\SNIP{SIGA-Paper-Statements:thm:sri-L-def-1}{%
\isa{\isaconst{sri{\isacharunderscore}{\kern0pt}L}\ \isavar{r}\ \isavar{{\isasympsi}}\ {\isasymequiv}\ \isaconst{sri{\isacharunderscore}{\kern0pt}T}\ {\isacharparenleft}{\kern0pt}\isavar{r}{\isacharcomma}{\kern0pt}\ \isaconst{sri{\isacharunderscore}{\kern0pt}lev}\ \isavar{r}\ \isavar{{\isasympsi}}{\isacharparenright}{\kern0pt}\ \isavar{{\isasympsi}}}%
}%
\SNIP{SIGA-Paper-Statements:thm:sri-wstrue-def-0}{%
\isakeywordONE{thm}\isamarkupfalse%
\ sri{\isacharunderscore}{\kern0pt}wstrue{\isacharunderscore}{\kern0pt}def%
\isanewline%
}%
\SNIP{SIGA-Paper-Statements:thm:sri-wstrue-def-1}{%
\isa{\isaconst{sri{\isacharunderscore}{\kern0pt}wstrue}\ \isavar{{\isasymsigma}}\ \isavar{t}\ {\isasymequiv}\ {\isasymexists}\isabound{s}{\isachardot}{\kern0pt}\ \isaconst{rkT}\ \isabound{s}\ {\isacharparenleft}{\kern0pt}\isavar{{\isasymsigma}}\ {\isasymdownharpoonleft}\ \isavar{t}{\isacharparenright}{\kern0pt}\ {\isasymlbrace}\isaconst{True}{\isasymrbrace}}%
}%
\SNIP{SIGA-Paper-Statements:thm:sri-owsjt-def-0}{%
\isakeywordONE{thm}\isamarkupfalse%
\ sri{\isacharunderscore}{\kern0pt}owsjt{\isacharunderscore}{\kern0pt}def%
\isanewline%
}%
\SNIP{SIGA-Paper-Statements:thm:sri-owsjt-def-1}{%
\isa{\isaconst{sri{\isacharunderscore}{\kern0pt}owsjt}\ \isavar{H}\ \isavar{c}\ {\isacharequal}{\kern0pt}\ {\isacharparenleft}{\kern0pt}{\isasymforall}\isabound{{\isasymsigma}}{\isachardot}{\kern0pt}\ \isaconst{sri{\isacharunderscore}{\kern0pt}ws}\ \isabound{{\isasymsigma}}\ {\isasymlongrightarrow}\ \isaconst{sri{\isacharunderscore}{\kern0pt}whsat}\ \isabound{{\isasymsigma}}\ \isavar{H}\ {\isasymlongrightarrow}\ \isaconst{sri{\isacharunderscore}{\kern0pt}wstrue}\ \isabound{{\isasymsigma}}\ \isavar{c}{\isacharparenright}{\kern0pt}}%
}%
\SNIP{SIGA-Paper-Statements:thm:sri-hostv-def-0}{%
\isakeywordONE{thm}\isamarkupfalse%
\ sri{\isacharunderscore}{\kern0pt}hostv{\isacharunderscore}{\kern0pt}def%
\isanewline%
}%
\SNIP{SIGA-Paper-Statements:thm:sri-hostv-def-1}{%
\isa{\isaconst{sri{\isacharunderscore}{\kern0pt}hostv}\ \isavar{slt}\ \isavar{sR}\ \isavar{E}\ \isavar{ar}\ \isavar{lv}\ \isavar{ante}\ \isavar{X}\ {\isasymequiv}\ \isaconst{sri{\isacharunderscore}{\kern0pt}host}\ \isavar{slt}\ \isavar{sR}\ \isavar{E}\ \isavar{ar}\ \isavar{lv}\ \isavar{ante}\ \isavar{X}\ {\isasymand}\ \isaconst{sri{\isacharunderscore}{\kern0pt}ordv}\ \isavar{slt}\ \isavar{sR}}%
}%
\SNIP{SIGA-Paper-Statements:thm:sri-hostv0-def-0}{%
\isakeywordONE{thm}\isamarkupfalse%
\ sri{\isacharunderscore}{\kern0pt}hostv{\isadigit{0}}{\isacharunderscore}{\kern0pt}def%
\isanewline%
}%
\SNIP{SIGA-Paper-Statements:thm:sri-hostv0-def-1}{%
\isa{\isaconst{sri{\isacharunderscore}{\kern0pt}hostv{\isadigit{0}}}\ \isavar{slt}\ \isavar{sR}\ \isavar{E}\ \isavar{ar}\ \isavar{lv}\ \isavar{ante}\ \isavar{X}\ {\isasymequiv}\ \isaconst{sri{\isacharunderscore}{\kern0pt}hostv}\ \isavar{slt}\ \isavar{sR}\ \isavar{E}\ \isavar{ar}\ \isavar{lv}\ \isavar{ante}\ \isavar{X}}%
}%
\SNIP{SIGA-Paper-Statements:thm:sri-sound-def-0}{%
\isakeywordONE{thm}\isamarkupfalse%
\ sri{\isacharunderscore}{\kern0pt}sound{\isacharunderscore}{\kern0pt}def%
\isanewline%
}%
\SNIP{SIGA-Paper-Statements:thm:sri-sound-def-1}{%
\isa{\isaconst{sri{\isacharunderscore}{\kern0pt}sound}\ \isavar{slt}\ \isavar{sR}\ \isavar{E}\ \isavar{ar}\ \isavar{lv}\ \isavar{ante}\ \isavar{X}\ {\isasymequiv}\ \isaconst{sri{\isacharunderscore}{\kern0pt}hostv{\isadigit{0}}}\ \isavar{slt}\ \isavar{sR}\ \isavar{E}\ \isavar{ar}\ \isavar{lv}\ \isavar{ante}\ \isavar{X}\ {\isasymand}\ \isaconst{sri{\isacharunderscore}{\kern0pt}sound{\isacharunderscore}{\kern0pt}axioms}\ \isavar{slt}\ \isavar{E}\ \isavar{ar}\ \isavar{lv}\ \isavar{ante}\ \isavar{X}}%
}%
\SNIP{SIGA-Paper-Statements:thm:sri-sound-axioms-def-0}{%
\isakeywordONE{thm}\isamarkupfalse%
\ sri{\isacharunderscore}{\kern0pt}sound{\isacharunderscore}{\kern0pt}axioms{\isacharunderscore}{\kern0pt}def%
\isanewline%
}%
\SNIP{SIGA-Paper-Statements:thm:sri-sound-axioms-def-1}{%
\isa{\isaconst{sri{\isacharunderscore}{\kern0pt}sound{\isacharunderscore}{\kern0pt}axioms}\ \isavar{slt}\ \isavar{E}\ \isavar{ar}\ \isavar{lv}\ \isavar{ante}\ \isavar{X}\ {\isasymequiv}\ {\isasymforall}\isabound{P}\ \isabound{H}\ \isabound{c}{\isachardot}{\kern0pt}\ \isavar{X}\ \isabound{P}\ \isabound{H}\ \isabound{c}\ {\isasymlongrightarrow}\ \isaconst{prf{\isacharunderscore}{\kern0pt}derives{\isachardot}{\kern0pt}valid}\ {\isacharparenleft}{\kern0pt}\isaconst{sri{\isacharunderscore}{\kern0pt}host{\isachardot}{\kern0pt}sri{\isacharunderscore}{\kern0pt}derives}\ \isavar{E}\ \isavar{ar}\ \isavar{ante}\ \isavar{X}\ {\isacharparenleft}{\kern0pt}{\isasymlambda}{\isacharunderscore}{\kern0pt}\ {\isacharunderscore}{\kern0pt}{\isachardot}{\kern0pt}\ {\isacharbrackleft}{\kern0pt}{\isacharbrackright}{\kern0pt}{\isacharparenright}{\kern0pt}{\isacharparenright}{\kern0pt}\ \isabound{P}\ {\isasymlongrightarrow}\ {\isacharparenleft}{\kern0pt}{\isasymforall}\isabound{H{\isacharprime}{\kern0pt}}\ \isabound{c{\isacharprime}{\kern0pt}}{\isachardot}{\kern0pt}\ \isabound{P}\ {\isasymC}{\isasymlbrakk}\isabound{H{\isacharprime}{\kern0pt}}\ {\isasymturnstile}\ \isabound{c{\isacharprime}{\kern0pt}}{\isasymrbrakk}\ {\isasymlongrightarrow}\ \isaconst{wfcW}\ {\isacharparenleft}{\kern0pt}\isaconst{gigc{\isachardot}{\kern0pt}wftx}\ \isavar{E}{\isacharparenright}{\kern0pt}\ \isabound{H{\isacharprime}{\kern0pt}}\ {\isasymlongrightarrow}\ \isaconst{sri{\isacharunderscore}{\kern0pt}host{\isachardot}{\kern0pt}sri{\isacharunderscore}{\kern0pt}owsjt}\ \isavar{slt}\ \isavar{E}\ \isavar{ar}\ \isavar{lv}\ \isavar{ante}\ \isavar{X}\ {\isacharparenleft}{\kern0pt}{\isasymlambda}{\isacharunderscore}{\kern0pt}\ {\isacharunderscore}{\kern0pt}{\isachardot}{\kern0pt}\ {\isacharbrackleft}{\kern0pt}{\isacharbrackright}{\kern0pt}{\isacharparenright}{\kern0pt}\ \isabound{H{\isacharprime}{\kern0pt}}\ \isabound{c{\isacharprime}{\kern0pt}}{\isacharparenright}{\kern0pt}\ {\isasymlongrightarrow}\ \isaconst{wfcW}\ {\isacharparenleft}{\kern0pt}\isaconst{gigc{\isachardot}{\kern0pt}wftx}\ \isavar{E}{\isacharparenright}{\kern0pt}\ \isabound{H}\ {\isasymlongrightarrow}\ \isaconst{sri{\isacharunderscore}{\kern0pt}host{\isachardot}{\kern0pt}sri{\isacharunderscore}{\kern0pt}owsjt}\ \isavar{slt}\ \isavar{E}\ \isavar{ar}\ \isavar{lv}\ \isavar{ante}\ \isavar{X}\ {\isacharparenleft}{\kern0pt}{\isasymlambda}{\isacharunderscore}{\kern0pt}\ {\isacharunderscore}{\kern0pt}{\isachardot}{\kern0pt}\ {\isacharbrackleft}{\kern0pt}{\isacharbrackright}{\kern0pt}{\isacharparenright}{\kern0pt}\ \isabound{H}\ \isabound{c}}%
}%
\SNIP{SIGA-Paper-Statements:context:rga+4-0}{%
\isakeywordONE{context}\isamarkupfalse%
\ rga%
}%
\SNIP{SIGA-Paper-Statements:thm:sgf-sound-0}{%
\isakeywordONE{thm}\isamarkupfalse%
\ sgf{\isacharunderscore}{\kern0pt}sound%
\isanewline%
}%
\SNIP{SIGA-Paper-Statements:thm:sgf-sound-1}{%
\isa{{\isasymlbrakk}\isaconst{sri{\isacharunderscore}{\kern0pt}tab}\ \isavar{slt}\ \isavar{sR}\ \isavar{E}\ \isavar{ar}\ \isavar{lv}\ \isavar{ante}{\isacharsemicolon}{\kern0pt}\ \isaconst{sri{\isacharunderscore}{\kern0pt}ordv}\ \isavar{slt}\ \isavar{sR}{\isasymrbrakk}\ {\isasymLongrightarrow}\ \isaconst{sri{\isacharunderscore}{\kern0pt}sound}\ \isavar{slt}\ \isavar{sR}\ \isavar{E}\ \isavar{ar}\ \isavar{lv}\ \isavar{ante}\ {\isacharparenleft}{\kern0pt}\isaconst{sri{\isacharunderscore}{\kern0pt}tab{\isachardot}{\kern0pt}sgf{\isacharunderscore}{\kern0pt}gfix}\ \isavar{E}\ \isavar{ar}{\isacharparenright}{\kern0pt}}%
}%
\SNIP{SIGA-Paper-Statements:thm:sgf-hostv-def-0}{%
\isakeywordONE{thm}\isamarkupfalse%
\ sgf{\isacharunderscore}{\kern0pt}hostv{\isacharunderscore}{\kern0pt}def%
\isanewline%
}%
\SNIP{SIGA-Paper-Statements:thm:sgf-hostv-def-1}{%
\isa{\isaconst{sgf{\isacharunderscore}{\kern0pt}hostv}\ \isavar{slt}\ \isavar{sR}\ \isavar{E}\ \isavar{ar}\ \isavar{lv}\ \isavar{ante}\ {\isasymequiv}\ \isaconst{sgf{\isacharunderscore}{\kern0pt}host{\isadigit{0}}}\ \isavar{slt}\ \isavar{sR}\ \isavar{E}\ \isavar{ar}\ \isavar{lv}\ \isavar{ante}\ {\isasymand}\ \isaconst{sri{\isacharunderscore}{\kern0pt}ordv}\ \isavar{slt}\ \isavar{sR}}%
}%
\SNIP{SIGA-Paper-Statements:context:sgf-hostv-0}{%
\isakeywordONE{context}\isamarkupfalse%
\ sgf{\isacharunderscore}{\kern0pt}hostv%
}%
\SNIP{SIGA-Paper-Statements:thm:sgf-consistent-0}{%
\isakeywordONE{thm}\isamarkupfalse%
\ sgf{\isacharunderscore}{\kern0pt}consistent%
\isanewline%
}%
\SNIP{SIGA-Paper-Statements:thm:sgf-consistent-1}{%
\isa{{\isasymnot}\ {\isasymemptyset}\ {\isasymturnstile}\ \isactrlbold {\isadigit{0}}\ \isactrlbold {\isacharequal}{\kern0pt}\ \isactrlbold n{\isadigit{1}}}%
}%
\SNIP{SIGA-Paper-Statements:thm:sgf-consistent-at-0}{%
\isakeywordONE{thm}\isamarkupfalse%
\ sgf{\isacharunderscore}{\kern0pt}consistent{\isacharunderscore}{\kern0pt}at%
\isanewline%
}%
\SNIP{SIGA-Paper-Statements:thm:sgf-consistent-at-1}{%
\isa{{\isasymnot}\ \isaconst{prf{\isacharunderscore}{\kern0pt}derives{\isachardot}{\kern0pt}entails}\ {\isacharparenleft}{\kern0pt}\isaconst{sri{\isacharunderscore}{\kern0pt}host{\isachardot}{\kern0pt}sri{\isacharunderscore}{\kern0pt}derives}\ \isafree{E}\ \isafree{ar}\ \isafree{ante}\ \isaconst{sgf{\isacharunderscore}{\kern0pt}gfix}\ \isavar{b}{\isacharparenright}{\kern0pt}\ {\isasymemptyset}\ {\isacharparenleft}{\kern0pt}\isactrlbold {\isadigit{0}}\ \isactrlbold {\isacharequal}{\kern0pt}\ \isactrlbold n{\isadigit{1}}{\isacharparenright}{\kern0pt}}%
}%
\SNIP{SIGA-Paper-Statements:thm:sgf-true-iff-0}{%
\isakeywordONE{thm}\isamarkupfalse%
\ sgf{\isacharunderscore}{\kern0pt}true{\isacharunderscore}{\kern0pt}iff%
\isanewline%
}%
\SNIP{SIGA-Paper-Statements:thm:sgf-true-iff-1}{%
\isa{\isaconst{wftx}\ \isafree{E}\ \isavar{c}\ {\isasymLongrightarrow}\ {\isacharparenleft}{\kern0pt}{\isasymemptyset}\ {\isasymturnstile}\ \isavar{c}{\isacharparenright}{\kern0pt}\ {\isacharequal}{\kern0pt}\ {\isacharparenleft}{\kern0pt}{\isasymexists}\isabound{s}{\isachardot}{\kern0pt}\ \isaconst{rkT}\ \isabound{s}\ \isavar{c}\ {\isasymlbrace}\isaconst{True}{\isasymrbrace}{\isacharparenright}{\kern0pt}}%
}%
\SNIP{SIGA-Paper-Statements:thm:sgf-disj-prop-0}{%
\isakeywordONE{thm}\isamarkupfalse%
\ sgf{\isacharunderscore}{\kern0pt}disj{\isacharunderscore}{\kern0pt}prop%
\isanewline%
}%
\SNIP{SIGA-Paper-Statements:thm:sgf-disj-prop-1}{%
\isa{{\isasymemptyset}\ {\isasymturnstile}\ \isavar{a}\ \isactrlbold {\isasymor}\ \isavar{b}\ {\isasymLongrightarrow}\ {\isasymemptyset}\ {\isasymturnstile}\ \isavar{a}\ {\isasymor}\ {\isasymemptyset}\ {\isasymturnstile}\ \isavar{b}}%
}%
\SNIP{SIGA-Paper-Statements:thm:sgf-not-all-witness-0}{%
\isakeywordONE{thm}\isamarkupfalse%
\ sgf{\isacharunderscore}{\kern0pt}not{\isacharunderscore}{\kern0pt}all{\isacharunderscore}{\kern0pt}witness%
\isanewline%
}%
\SNIP{SIGA-Paper-Statements:thm:sgf-not-all-witness-1}{%
\isa{{\isasymemptyset}\ {\isasymturnstile}\ \isactrlbold {\isasymnot}\isactrlbold A\ \isactrlbold {\isasymcdot}\ \isavar{u}\ {\isasymLongrightarrow}\ {\isasymexists}\isabound{n}{\isachardot}{\kern0pt}\ {\isasymemptyset}\ {\isasymturnstile}\ \isactrlbold {\isasymnot}\isavar{u}\ \isactrlbold {\isasymcdot}\ {\isacharparenleft}{\kern0pt}\isactrlbold n\isabound{n}{\isacharparenright}{\kern0pt}}%
}%
\SNIP{SIGA-Paper-Statements:thm:sgf-ri-iff-0}{%
\isakeywordONE{thm}\isamarkupfalse%
\ sgf{\isacharunderscore}{\kern0pt}ri{\isacharunderscore}{\kern0pt}iff%
\isanewline%
}%
\SNIP{SIGA-Paper-Statements:thm:sgf-ri-iff-1}{%
\isa{{\isasymlbrakk}\isavar{k}\ {\isasymin}\ \isafree{E}{\isacharsemicolon}{\kern0pt}\ \isaconst{length}\ \isavar{ns}\ {\isacharequal}{\kern0pt}\ \isafree{ar}\ \isavar{k}{\isasymrbrakk}\ {\isasymLongrightarrow}\ {\isacharparenleft}{\kern0pt}{\isasymemptyset}\ {\isasymturnstile}\ \isaconst{sri{\isacharunderscore}{\kern0pt}F}\ \isavar{k}\ {\isacharparenleft}{\kern0pt}\isaconst{map}\ \isaconst{trm{\isacharunderscore}{\kern0pt}num}\ \isavar{ns}{\isacharparenright}{\kern0pt}\ \isavar{b}{\isacharparenright}{\kern0pt}\ {\isacharequal}{\kern0pt}\ {\isacharparenleft}{\kern0pt}{\isacharbraceleft}{\kern0pt}{\isacharbar}{\kern0pt}\isafree{ante}\ \isavar{k}\ {\isacharparenleft}{\kern0pt}\isaconst{map}\ \isaconst{trm{\isacharunderscore}{\kern0pt}num}\ \isavar{ns}{\isacharparenright}{\kern0pt}{\isacharbar}{\kern0pt}{\isacharbraceright}{\kern0pt}\ {\isasymturnstile}\ \isavar{b}{\isacharparenright}{\kern0pt}}%
}%
\SNIP{SIGA-Paper-Statements:context:rga+5-0}{%
\isakeywordONE{context}\isamarkupfalse%
\ rga%
}%
\SNIP{SIGA-Paper-Statements:thm:sgv-empty-step-0}{%
\isakeywordONE{thm}\isamarkupfalse%
\ sgv{\isacharunderscore}{\kern0pt}empty{\isacharunderscore}{\kern0pt}step%
\isanewline%
}%
\SNIP{SIGA-Paper-Statements:thm:sgv-empty-step-1}{%
\isa{\isaconst{sri{\isacharunderscore}{\kern0pt}host{\isachardot}{\kern0pt}sri{\isacharunderscore}{\kern0pt}derives}\ {\isacharbraceleft}{\kern0pt}{\isacharbraceright}{\kern0pt}\ \isavar{ar}\ \isavar{ante}\ {\isacharparenleft}{\kern0pt}\isaconst{sri{\isacharunderscore}{\kern0pt}tab{\isachardot}{\kern0pt}sgf{\isacharunderscore}{\kern0pt}gfix}\ {\isacharbraceleft}{\kern0pt}{\isacharbraceright}{\kern0pt}\ \isavar{ar}{\isacharparenright}{\kern0pt}\ {\isacharparenleft}{\kern0pt}{\isasymlambda}{\isacharunderscore}{\kern0pt}\ {\isacharunderscore}{\kern0pt}{\isachardot}{\kern0pt}\ {\isacharbrackleft}{\kern0pt}{\isacharbrackright}{\kern0pt}{\isacharparenright}{\kern0pt}\ {\isacharequal}{\kern0pt}\ \isaconst{gi{\isachardot}{\kern0pt}derives}}%
}%
\SNIP{SIGA-Paper-Statements:thm:sgv-empty-iga-0}{%
\isakeywordONE{thm}\isamarkupfalse%
\ sgv{\isacharunderscore}{\kern0pt}empty{\isacharunderscore}{\kern0pt}iga%
\isanewline%
}%
\SNIP{SIGA-Paper-Statements:thm:sgv-empty-iga-1}{%
\isa{\isaconst{prf{\isacharunderscore}{\kern0pt}derives{\isachardot}{\kern0pt}entails}\ {\isacharparenleft}{\kern0pt}\isaconst{sri{\isacharunderscore}{\kern0pt}host{\isachardot}{\kern0pt}sri{\isacharunderscore}{\kern0pt}derives}\ {\isacharbraceleft}{\kern0pt}{\isacharbraceright}{\kern0pt}\ \isavar{ar}\ \isavar{ante}\ {\isacharparenleft}{\kern0pt}\isaconst{sri{\isacharunderscore}{\kern0pt}tab{\isachardot}{\kern0pt}sgf{\isacharunderscore}{\kern0pt}gfix}\ {\isacharbraceleft}{\kern0pt}{\isacharbraceright}{\kern0pt}\ \isavar{ar}{\isacharparenright}{\kern0pt}\ {\isacharparenleft}{\kern0pt}{\isasymlambda}{\isacharunderscore}{\kern0pt}\ {\isacharunderscore}{\kern0pt}{\isachardot}{\kern0pt}\ {\isacharbrackleft}{\kern0pt}{\isacharbrackright}{\kern0pt}{\isacharparenright}{\kern0pt}{\isacharparenright}{\kern0pt}\ \isavar{{\isasymGamma}}\ \isavar{c}\ {\isacharequal}{\kern0pt}\ \isaconst{prf{\isacharunderscore}{\kern0pt}derives{\isachardot}{\kern0pt}entails}\ \isaconst{gi{\isachardot}{\kern0pt}derives}\ \isavar{{\isasymGamma}}\ \isavar{c}}%
}%
\SNIP{SIGA-Paper-Statements:context:sri-host0-0}{%
\isakeywordONE{context}\isamarkupfalse%
\ sri{\isacharunderscore}{\kern0pt}host{\isadigit{0}}%
}%
\SNIP{SIGA-Paper-Statements:thm:sri-complete-open-0}{%
\isakeywordONE{thm}\isamarkupfalse%
\ sri{\isacharunderscore}{\kern0pt}complete{\isacharunderscore}{\kern0pt}open%
\isanewline%
}%
\SNIP{SIGA-Paper-Statements:thm:sri-complete-open-1}{%
\isa{{\isasymlbrakk}\isaconst{wftx}\ \isafree{E}\ \isavar{c}{\isacharsemicolon}{\kern0pt}\ \isaconst{rko}\ \isavar{L}\ \isavar{Kp}\ \isavar{s}\ \isavar{c}\ {\isasymlbrace}\isaconst{True}{\isasymrbrace}{\isasymrbrakk}\ {\isasymLongrightarrow}\ {\isasymemptyset}\ {\isasymturnstile}\ \isavar{c}}%
}%
\SNIP{SIGA-Paper-Statements:context:sri-hostv0-0}{%
\isakeywordONE{context}\isamarkupfalse%
\ sri{\isacharunderscore}{\kern0pt}hostv{\isadigit{0}}%
}%
\SNIP{SIGA-Paper-Statements:thm:sri-sound-iff-truths-0}{%
\isakeywordONE{thm}\isamarkupfalse%
\ sri{\isacharunderscore}{\kern0pt}sound{\isacharunderscore}{\kern0pt}iff{\isacharunderscore}{\kern0pt}truths%
\isanewline%
}%
\SNIP{SIGA-Paper-Statements:thm:sri-sound-iff-truths-1}{%
\isa{\isaconst{sri{\isacharunderscore}{\kern0pt}sound}\ \isafree{slt}\ \isafree{sR}\ \isafree{E}\ \isafree{ar}\ \isafree{lv}\ \isafree{ante}\ \isafree{X}\ {\isacharequal}{\kern0pt}\ {\isacharparenleft}{\kern0pt}{\isasymforall}\isabound{c}{\isachardot}{\kern0pt}\ \isaconst{wftx}\ \isafree{E}\ \isabound{c}\ {\isasymlongrightarrow}\ {\isacharparenleft}{\kern0pt}{\isasymemptyset}\ {\isasymturnstile}\ \isabound{c}{\isacharparenright}{\kern0pt}\ {\isacharequal}{\kern0pt}\ {\isacharparenleft}{\kern0pt}{\isasymexists}\isabound{s}{\isachardot}{\kern0pt}\ \isaconst{rkT}\ \isabound{s}\ \isabound{c}\ {\isasymlbrace}\isaconst{True}{\isasymrbrace}{\isacharparenright}{\kern0pt}{\isacharparenright}{\kern0pt}}%
}%
\SNIP{SIGA-Paper-Statements:thm:sri-tab-re-def-0}{%
\isakeywordONE{thm}\isamarkupfalse%
\ sri{\isacharunderscore}{\kern0pt}tab{\isacharunderscore}{\kern0pt}re{\isacharunderscore}{\kern0pt}def%
\isanewline%
}%
\SNIP{SIGA-Paper-Statements:thm:sri-tab-re-def-1}{%
\isa{\isaconst{sri{\isacharunderscore}{\kern0pt}tab{\isacharunderscore}{\kern0pt}re}\ \isavar{slt}\ \isavar{sR}\ \isavar{E}\ \isavar{ar}\ \isavar{lv}\ \isavar{ante}\ \isavar{arC}\ \isavar{anteC}\ {\isasymequiv}\ \isaconst{sri{\isacharunderscore}{\kern0pt}tab}\ \isavar{slt}\ \isavar{sR}\ \isavar{E}\ \isavar{ar}\ \isavar{lv}\ \isavar{ante}\ {\isasymand}\ \isaconst{sri{\isacharunderscore}{\kern0pt}tab{\isacharunderscore}{\kern0pt}re{\isacharunderscore}{\kern0pt}axioms}\ \isavar{E}\ \isavar{ar}\ \isavar{ante}\ \isavar{arC}\ \isavar{anteC}}%
}%
\SNIP{SIGA-Paper-Statements:thm:sri-tab-re-axioms-def-0}{%
\isakeywordONE{thm}\isamarkupfalse%
\ sri{\isacharunderscore}{\kern0pt}tab{\isacharunderscore}{\kern0pt}re{\isacharunderscore}{\kern0pt}axioms{\isacharunderscore}{\kern0pt}def%
\isanewline%
}%
\SNIP{SIGA-Paper-Statements:thm:sri-tab-re-axioms-def-1}{%
\isa{\isaconst{sri{\isacharunderscore}{\kern0pt}tab{\isacharunderscore}{\kern0pt}re{\isacharunderscore}{\kern0pt}axioms}\ \isavar{E}\ \isavar{ar}\ \isavar{ante}\ \isavar{arC}\ \isavar{anteC}\ {\isasymequiv}\ {\isacharparenleft}{\kern0pt}\isaconst{n{\isadigit{2}}pr}\ {\isacharparenleft}{\kern0pt}{\isasymlambda}\isabound{x}\ \isabound{y}{\isachardot}{\kern0pt}\ {\isasymlbrace}\isabound{x}\ {\isasymin}\ \isavar{E}{\isasymrbrace}{\isacharparenright}{\kern0pt}\ {\isasymand}\ \isaconst{n{\isadigit{2}}pr}\ \isavar{arC}{\isacharparenright}{\kern0pt}\ {\isasymand}\ {\isacharparenleft}{\kern0pt}{\isasymforall}\isabound{k}\ \isabound{y}{\isachardot}{\kern0pt}\ \isabound{k}\ {\isasymin}\ \isavar{E}\ {\isasymlongrightarrow}\ \isavar{arC}\ \isabound{k}\ \isabound{y}\ {\isacharequal}{\kern0pt}\ \isavar{ar}\ \isabound{k}{\isacharparenright}{\kern0pt}\ {\isasymand}\ \isaconst{n{\isadigit{2}}pr}\ \isavar{anteC}\ {\isasymand}\ {\isacharparenleft}{\kern0pt}{\isasymforall}\isabound{k}\ \isabound{ts}{\isachardot}{\kern0pt}\ \isabound{k}\ {\isasymin}\ \isavar{E}\ {\isasymlongrightarrow}\ \isaconst{length}\ \isabound{ts}\ {\isacharequal}{\kern0pt}\ \isavar{ar}\ \isabound{k}\ {\isasymlongrightarrow}\ \isavar{anteC}\ \isabound{k}\ {\isasymlbrace}\isabound{ts}{\isasymrbrace}\ {\isacharequal}{\kern0pt}\ {\isasymlbrace}\isavar{ante}\ \isabound{k}\ \isabound{ts}{\isasymrbrace}{\isacharparenright}{\kern0pt}}%
}%
\SNIP{SIGA-Paper-Statements:thm:sri-tab-rev-def-0}{%
\isakeywordONE{thm}\isamarkupfalse%
\ sri{\isacharunderscore}{\kern0pt}tab{\isacharunderscore}{\kern0pt}rev{\isacharunderscore}{\kern0pt}def%
\isanewline%
}%
\SNIP{SIGA-Paper-Statements:thm:sri-tab-rev-def-1}{%
\isa{\isaconst{sri{\isacharunderscore}{\kern0pt}tab{\isacharunderscore}{\kern0pt}rev}\ \isavar{slt}\ \isavar{sR}\ \isavar{E}\ \isavar{ar}\ \isavar{lv}\ \isavar{ante}\ \isavar{arC}\ \isavar{anteC}\ {\isasymequiv}\ \isaconst{sri{\isacharunderscore}{\kern0pt}tab{\isacharunderscore}{\kern0pt}re}\ \isavar{slt}\ \isavar{sR}\ \isavar{E}\ \isavar{ar}\ \isavar{lv}\ \isavar{ante}\ \isavar{arC}\ \isavar{anteC}\ {\isasymand}\ \isaconst{sri{\isacharunderscore}{\kern0pt}ordv}\ \isavar{slt}\ \isavar{sR}}%
}%
\SNIP{SIGA-Paper-Statements:context:rga+6-0}{%
\isakeywordONE{context}\isamarkupfalse%
\ rga%
}%
\SNIP{SIGA-Paper-Statements:thm:sgm-pg-def-0}{%
\isakeywordONE{thm}\isamarkupfalse%
\ sgm{\isacharunderscore}{\kern0pt}pg{\isacharunderscore}{\kern0pt}def%
\isanewline%
}%
\SNIP{SIGA-Paper-Statements:thm:sgm-pg-def-1}{%
\isa{\isaconst{sgm{\isacharunderscore}{\kern0pt}pg}\ \isavar{slt}\ \isavar{sR}\ \isavar{E}\ \isavar{ar}\ \isavar{lv}\ \isavar{ante}\ \isavar{X}\ {\isacharequal}{\kern0pt}\ {\isacharparenleft}{\kern0pt}\isaconst{sri{\isacharunderscore}{\kern0pt}host}\ \isavar{slt}\ \isavar{sR}\ \isavar{E}\ \isavar{ar}\ \isavar{lv}\ \isavar{ante}\ \isavar{X}\ {\isasymand}\ \isaconst{n{\isadigit{2}}pr}\ {\isacharparenleft}{\kern0pt}{\isasymlambda}\isabound{x}\ \isabound{y}{\isachardot}{\kern0pt}\ {\isasymlbrace}\isaconst{try{\isacharunderscore}{\kern0pt}rule}\ {\isacharparenleft}{\kern0pt}\isaconst{sri{\isacharunderscore}{\kern0pt}host{\isachardot}{\kern0pt}sri{\isacharunderscore}{\kern0pt}derives}\ \isavar{E}\ \isavar{ar}\ \isavar{ante}\ \isavar{X}\ {\isacharparenleft}{\kern0pt}{\isasymlambda}{\isacharunderscore}{\kern0pt}\ {\isacharunderscore}{\kern0pt}{\isachardot}{\kern0pt}\ {\isacharbrackleft}{\kern0pt}{\isacharbrackright}{\kern0pt}{\isacharparenright}{\kern0pt}{\isacharparenright}{\kern0pt}\ \isabound{x}\ \isabound{y}{\isasymrbrace}{\isacharparenright}{\kern0pt}\ {\isasymand}\ {\isacharparenleft}{\kern0pt}{\isasymforall}\isabound{c}{\isachardot}{\kern0pt}\ \isaconst{wftx}\ \isavar{E}\ \isabound{c}\ {\isasymlongrightarrow}\ \isaconst{prf{\isacharunderscore}{\kern0pt}derives{\isachardot}{\kern0pt}entails}\ {\isacharparenleft}{\kern0pt}\isaconst{sri{\isacharunderscore}{\kern0pt}host{\isachardot}{\kern0pt}sri{\isacharunderscore}{\kern0pt}derives}\ \isavar{E}\ \isavar{ar}\ \isavar{ante}\ \isavar{X}\ {\isacharparenleft}{\kern0pt}{\isasymlambda}{\isacharunderscore}{\kern0pt}\ {\isacharunderscore}{\kern0pt}{\isachardot}{\kern0pt}\ {\isacharbrackleft}{\kern0pt}{\isacharbrackright}{\kern0pt}{\isacharparenright}{\kern0pt}{\isacharparenright}{\kern0pt}\ {\isasymemptyset}\ \isabound{c}\ {\isacharequal}{\kern0pt}\ {\isacharparenleft}{\kern0pt}{\isasymexists}\isabound{s}{\isachardot}{\kern0pt}\ \isaconst{sri{\isacharunderscore}{\kern0pt}host{\isachardot}{\kern0pt}rko}\ \isavar{E}\ \isavar{ar}\ \isavar{lv}\ \isavar{ante}\ \isavar{X}\ {\isacharparenleft}{\kern0pt}{\isasymlambda}{\isacharunderscore}{\kern0pt}\ {\isacharunderscore}{\kern0pt}{\isachardot}{\kern0pt}\ {\isacharbrackleft}{\kern0pt}{\isacharbrackright}{\kern0pt}{\isacharparenright}{\kern0pt}\ {\isacharparenleft}{\kern0pt}\isaconst{sri{\isacharunderscore}{\kern0pt}host{\isachardot}{\kern0pt}sri{\isacharunderscore}{\kern0pt}L}\ \isavar{slt}\ \isavar{E}\ \isavar{ar}\ \isavar{lv}\ \isavar{ante}\ \isavar{X}\ {\isacharparenleft}{\kern0pt}{\isasymlambda}{\isacharunderscore}{\kern0pt}\ {\isacharunderscore}{\kern0pt}{\isachardot}{\kern0pt}\ {\isacharbrackleft}{\kern0pt}{\isacharbrackright}{\kern0pt}{\isacharparenright}{\kern0pt}{\isacharparenright}{\kern0pt}\ {\isacharparenleft}{\kern0pt}{\isasymlambda}{\isacharunderscore}{\kern0pt}{\isachardot}{\kern0pt}\ \isaconst{True}{\isacharparenright}{\kern0pt}\ \isabound{s}\ \isabound{c}\ {\isasymlbrace}\isaconst{True}{\isasymrbrace}{\isacharparenright}{\kern0pt}{\isacharparenright}{\kern0pt}{\isacharparenright}{\kern0pt}}%
}%
\SNIP{SIGA-Paper-Statements:thm:sgm-pg-iff-0}{%
\isakeywordONE{thm}\isamarkupfalse%
\ sgm{\isacharunderscore}{\kern0pt}pg{\isacharunderscore}{\kern0pt}iff%
\isanewline%
}%
\SNIP{SIGA-Paper-Statements:thm:sgm-pg-iff-1}{%
\isa{{\isasymlbrakk}\isaconst{sri{\isacharunderscore}{\kern0pt}host}\ \isavar{slt}\ \isavar{sR}\ \isavar{E}\ \isavar{ar}\ \isavar{lv}\ \isavar{ante}\ \isavar{X}{\isacharsemicolon}{\kern0pt}\ \isaconst{n{\isadigit{2}}pr}\ {\isacharparenleft}{\kern0pt}{\isasymlambda}\isabound{x}\ \isabound{y}{\isachardot}{\kern0pt}\ {\isasymlbrace}\isaconst{try{\isacharunderscore}{\kern0pt}rule}\ {\isacharparenleft}{\kern0pt}\isaconst{sri{\isacharunderscore}{\kern0pt}host{\isachardot}{\kern0pt}sri{\isacharunderscore}{\kern0pt}derives}\ \isavar{E}\ \isavar{ar}\ \isavar{ante}\ \isavar{X}\ {\isacharparenleft}{\kern0pt}{\isasymlambda}{\isacharunderscore}{\kern0pt}\ {\isacharunderscore}{\kern0pt}{\isachardot}{\kern0pt}\ {\isacharbrackleft}{\kern0pt}{\isacharbrackright}{\kern0pt}{\isacharparenright}{\kern0pt}{\isacharparenright}{\kern0pt}\ \isabound{x}\ \isabound{y}{\isasymrbrace}{\isacharparenright}{\kern0pt}{\isacharsemicolon}{\kern0pt}\ \isaconst{sri{\isacharunderscore}{\kern0pt}ordv}\ \isavar{slt}\ \isavar{sR}{\isasymrbrakk}\ {\isasymLongrightarrow}\ \isaconst{sgm{\isacharunderscore}{\kern0pt}pg}\ \isavar{slt}\ \isavar{sR}\ \isavar{E}\ \isavar{ar}\ \isavar{lv}\ \isavar{ante}\ \isavar{X}\ {\isacharequal}{\kern0pt}\ \isaconst{sri{\isacharunderscore}{\kern0pt}sound}\ \isavar{slt}\ \isavar{sR}\ \isavar{E}\ \isavar{ar}\ \isavar{lv}\ \isavar{ante}\ \isavar{X}}%
}%
\SNIP{SIGA-Paper-Statements:context:sri-tab-re-0}{%
\isakeywordONE{context}\isamarkupfalse%
\ sri{\isacharunderscore}{\kern0pt}tab{\isacharunderscore}{\kern0pt}re%
}%
\SNIP{SIGA-Paper-Statements:thm:sgm-gfix-thms-re-0}{%
\isakeywordONE{thm}\isamarkupfalse%
\ sgm{\isacharunderscore}{\kern0pt}gfix{\isacharunderscore}{\kern0pt}thms{\isacharunderscore}{\kern0pt}re%
\isanewline%
}%
\SNIP{SIGA-Paper-Statements:thm:sgm-gfix-thms-re-1}{%
\isa{\isaconst{renp}\ {\isacharparenleft}{\kern0pt}{\isasymlambda}\isabound{k}{\isachardot}{\kern0pt}\ \isaconst{prf{\isacharunderscore}{\kern0pt}derives{\isachardot}{\kern0pt}entails}\ {\isacharparenleft}{\kern0pt}\isaconst{sri{\isacharunderscore}{\kern0pt}host{\isachardot}{\kern0pt}sri{\isacharunderscore}{\kern0pt}derives}\ \isafree{E}\ \isafree{ar}\ \isafree{ante}\ \isaconst{sgf{\isacharunderscore}{\kern0pt}gfix}\ {\isacharparenleft}{\kern0pt}{\isasymlambda}{\isacharunderscore}{\kern0pt}\ {\isacharunderscore}{\kern0pt}{\isachardot}{\kern0pt}\ {\isacharbrackleft}{\kern0pt}{\isacharbrackright}{\kern0pt}{\isacharparenright}{\kern0pt}{\isacharparenright}{\kern0pt}\ {\isasymemptyset}\ {\isacharparenleft}{\kern0pt}\isaconst{decode}\ \isabound{k}{\isacharparenright}{\kern0pt}{\isacharparenright}{\kern0pt}}%
}%
\SNIP{SIGA-Paper-Statements:context:sri-tab-rev-0}{%
\isakeywordONE{context}\isamarkupfalse%
\ sri{\isacharunderscore}{\kern0pt}tab{\isacharunderscore}{\kern0pt}rev%
}%
\SNIP{SIGA-Paper-Statements:thm:sgm-gfix-pg-0}{%
\isakeywordONE{thm}\isamarkupfalse%
\ sgm{\isacharunderscore}{\kern0pt}gfix{\isacharunderscore}{\kern0pt}pg%
\isanewline%
}%
\SNIP{SIGA-Paper-Statements:thm:sgm-gfix-pg-1}{%
\isa{\isaconst{sgm{\isacharunderscore}{\kern0pt}pg}\ \isafree{slt}\ \isafree{sR}\ \isafree{E}\ \isafree{ar}\ \isafree{lv}\ \isafree{ante}\ \isaconst{sgf{\isacharunderscore}{\kern0pt}gfix}}%
}%
\SNIP{SIGA-Paper-Statements:thm:sgm-gfix-no-biv-0}{%
\isakeywordONE{thm}\isamarkupfalse%
\ sgm{\isacharunderscore}{\kern0pt}gfix{\isacharunderscore}{\kern0pt}no{\isacharunderscore}{\kern0pt}biv%
\isanewline%
}%
\SNIP{SIGA-Paper-Statements:thm:sgm-gfix-no-biv-1}{%
\isa{{\isasymexists}\isabound{x}{\isachardot}{\kern0pt}\ \isabound{x}\ {\isasymin}\ {\isacharminus}{\kern0pt}\ \isaconst{diagK}\ {\isasymand}\ {\isasymnot}\ \isaconst{prf{\isacharunderscore}{\kern0pt}derives{\isachardot}{\kern0pt}entails}\ {\isacharparenleft}{\kern0pt}\isaconst{sri{\isacharunderscore}{\kern0pt}host{\isachardot}{\kern0pt}sri{\isacharunderscore}{\kern0pt}derives}\ \isafree{E}\ \isafree{ar}\ \isafree{ante}\ \isaconst{sgf{\isacharunderscore}{\kern0pt}gfix}\ {\isacharparenleft}{\kern0pt}{\isasymlambda}{\isacharunderscore}{\kern0pt}\ {\isacharunderscore}{\kern0pt}{\isachardot}{\kern0pt}\ {\isacharbrackleft}{\kern0pt}{\isacharbrackright}{\kern0pt}{\isacharparenright}{\kern0pt}{\isacharparenright}{\kern0pt}\ {\isasymemptyset}\ {\isacharparenleft}{\kern0pt}\isactrlbold A\ \isactrlbold {\isasymcdot}\ \isaconst{ofam}\ \isabound{x}\ \isactrlbold B{\isacharparenright}{\kern0pt}}%
}%
\SNIP{SIGA-Paper-Statements:thm:sgm-gfix-halting-undecided-0}{%
\isakeywordONE{thm}\isamarkupfalse%
\ sgm{\isacharunderscore}{\kern0pt}gfix{\isacharunderscore}{\kern0pt}halting{\isacharunderscore}{\kern0pt}undecided%
\isanewline%
}%
\SNIP{SIGA-Paper-Statements:thm:sgm-gfix-halting-undecided-1}{%
\isa{{\isasymexists}\isabound{x}{\isachardot}{\kern0pt}\ \isabound{x}\ {\isasymin}\ {\isacharminus}{\kern0pt}\ \isaconst{diagK}\ {\isasymand}\ {\isasymnot}\ \isaconst{prf{\isacharunderscore}{\kern0pt}derives{\isachardot}{\kern0pt}entails}\ {\isacharparenleft}{\kern0pt}\isaconst{sri{\isacharunderscore}{\kern0pt}host{\isachardot}{\kern0pt}sri{\isacharunderscore}{\kern0pt}derives}\ \isafree{E}\ \isafree{ar}\ \isafree{ante}\ \isaconst{sgf{\isacharunderscore}{\kern0pt}gfix}\ {\isacharparenleft}{\kern0pt}{\isasymlambda}{\isacharunderscore}{\kern0pt}\ {\isacharunderscore}{\kern0pt}{\isachardot}{\kern0pt}\ {\isacharbrackleft}{\kern0pt}{\isacharbrackright}{\kern0pt}{\isacharparenright}{\kern0pt}{\isacharparenright}{\kern0pt}\ {\isasymemptyset}\ {\isacharparenleft}{\kern0pt}\isactrlbold A\ \isactrlbold {\isasymcdot}\ \isaconst{ofam}\ \isabound{x}{\isacharparenright}{\kern0pt}\ {\isasymand}\ {\isasymnot}\ \isaconst{prf{\isacharunderscore}{\kern0pt}derives{\isachardot}{\kern0pt}entails}\ {\isacharparenleft}{\kern0pt}\isaconst{sri{\isacharunderscore}{\kern0pt}host{\isachardot}{\kern0pt}sri{\isacharunderscore}{\kern0pt}derives}\ \isafree{E}\ \isafree{ar}\ \isafree{ante}\ \isaconst{sgf{\isacharunderscore}{\kern0pt}gfix}\ {\isacharparenleft}{\kern0pt}{\isasymlambda}{\isacharunderscore}{\kern0pt}\ {\isacharunderscore}{\kern0pt}{\isachardot}{\kern0pt}\ {\isacharbrackleft}{\kern0pt}{\isacharbrackright}{\kern0pt}{\isacharparenright}{\kern0pt}{\isacharparenright}{\kern0pt}\ {\isasymemptyset}\ {\isacharparenleft}{\kern0pt}\isactrlbold {\isasymnot}\isactrlbold A\ \isactrlbold {\isasymcdot}\ \isaconst{ofam}\ \isabound{x}{\isacharparenright}{\kern0pt}}%
}%
\SNIP{SIGA-Paper-Statements:context:rga+7-0}{%
\isakeywordONE{context}\isamarkupfalse%
\ rga%
}%
\SNIP{SIGA-Paper-Statements:thm:sgd-P0-tab-re-0}{%
\isakeywordONE{thm}\isamarkupfalse%
\ sgd{\isacharunderscore}{\kern0pt}P{\isadigit{0}}{\isacharunderscore}{\kern0pt}tab{\isacharunderscore}{\kern0pt}re%
\isanewline%
}%
\SNIP{SIGA-Paper-Statements:thm:sgd-P0-tab-re-1}{%
\isa{\isaconst{sri{\isacharunderscore}{\kern0pt}tab{\isacharunderscore}{\kern0pt}re}\ {\isacharparenleft}{\kern0pt}\isaconst{fst}\ \isaconst{sc{\isacharunderscore}{\kern0pt}P{\isadigit{0}}}{\isacharparenright}{\kern0pt}\ {\isacharparenleft}{\kern0pt}\isaconst{snd}\ \isaconst{sc{\isacharunderscore}{\kern0pt}P{\isadigit{0}}}{\isacharparenright}{\kern0pt}\ \isaconst{sc{\isacharunderscore}{\kern0pt}E}\ \isaconst{sc{\isacharunderscore}{\kern0pt}ar}\ \isaconst{sc{\isacharunderscore}{\kern0pt}rk}\ {\isacharparenleft}{\kern0pt}\isaconst{sc{\isacharunderscore}{\kern0pt}ante}\ \isaconst{sc{\isacharunderscore}{\kern0pt}A{\isadigit{0}}}\ {\isacharparenleft}{\kern0pt}\isaconst{snd}\ \isaconst{sc{\isacharunderscore}{\kern0pt}P{\isadigit{0}}}{\isacharparenright}{\kern0pt}{\isacharparenright}{\kern0pt}\ {\isacharparenleft}{\kern0pt}{\isasymlambda}\isabound{x}\ \isabound{y}{\isachardot}{\kern0pt}\ \isaconst{sc{\isacharunderscore}{\kern0pt}ar}\ \isabound{x}{\isacharparenright}{\kern0pt}\ {\isacharparenleft}{\kern0pt}{\isasymlambda}\isabound{x}\ \isabound{y}{\isachardot}{\kern0pt}\ {\isasymlbrace}\isaconst{sc{\isacharunderscore}{\kern0pt}ante}\ \isaconst{sc{\isacharunderscore}{\kern0pt}A{\isadigit{0}}}\ {\isacharparenleft}{\kern0pt}\isaconst{snd}\ \isaconst{sc{\isacharunderscore}{\kern0pt}P{\isadigit{0}}}{\isacharparenright}{\kern0pt}\ \isabound{x}\ {\isacharparenleft}{\kern0pt}\isaconst{decode}\ \isabound{y}{\isacharparenright}{\kern0pt}{\isasymrbrace}{\isacharparenright}{\kern0pt}}%
}%
\SNIP{SIGA-Paper-Statements:thm:sgd-P0-entails-re-0}{%
\isakeywordONE{thm}\isamarkupfalse%
\ sgd{\isacharunderscore}{\kern0pt}P{\isadigit{0}}{\isacharunderscore}{\kern0pt}entails{\isacharunderscore}{\kern0pt}re%
\isanewline%
}%
\SNIP{SIGA-Paper-Statements:thm:sgd-P0-entails-re-1}{%
\isa{\isaconst{renp}\ {\isacharparenleft}{\kern0pt}{\isasymlambda}\isabound{z}{\isachardot}{\kern0pt}\ \isaconst{prf{\isacharunderscore}{\kern0pt}derives{\isachardot}{\kern0pt}entails}\ {\isacharparenleft}{\kern0pt}\isaconst{sri{\isacharunderscore}{\kern0pt}host{\isachardot}{\kern0pt}sri{\isacharunderscore}{\kern0pt}derives}\ \isaconst{sc{\isacharunderscore}{\kern0pt}E}\ \isaconst{sc{\isacharunderscore}{\kern0pt}ar}\ {\isacharparenleft}{\kern0pt}\isaconst{sc{\isacharunderscore}{\kern0pt}ante}\ \isaconst{sc{\isacharunderscore}{\kern0pt}A{\isadigit{0}}}\ {\isacharparenleft}{\kern0pt}\isaconst{snd}\ \isaconst{sc{\isacharunderscore}{\kern0pt}P{\isadigit{0}}}{\isacharparenright}{\kern0pt}{\isacharparenright}{\kern0pt}\ {\isacharparenleft}{\kern0pt}\isaconst{sri{\isacharunderscore}{\kern0pt}tab{\isachardot}{\kern0pt}sgf{\isacharunderscore}{\kern0pt}gfix}\ \isaconst{sc{\isacharunderscore}{\kern0pt}E}\ \isaconst{sc{\isacharunderscore}{\kern0pt}ar}{\isacharparenright}{\kern0pt}\ {\isacharparenleft}{\kern0pt}{\isasymlambda}{\isacharunderscore}{\kern0pt}\ {\isacharunderscore}{\kern0pt}{\isachardot}{\kern0pt}\ {\isacharbrackleft}{\kern0pt}{\isacharbrackright}{\kern0pt}{\isacharparenright}{\kern0pt}{\isacharparenright}{\kern0pt}\ {\isacharparenleft}{\kern0pt}\isaconst{decode}\ {\isacharparenleft}{\kern0pt}\isaconst{cpx}\ \isabound{z}{\isacharparenright}{\kern0pt}{\isacharparenright}{\kern0pt}\ {\isacharparenleft}{\kern0pt}\isaconst{decode}\ {\isacharparenleft}{\kern0pt}\isaconst{cpy}\ \isabound{z}{\isacharparenright}{\kern0pt}{\isacharparenright}{\kern0pt}{\isacharparenright}{\kern0pt}}%
}%
\SNIP{SIGA-Paper-Statements:thm:sgd-P0-thms-re-0}{%
\isakeywordONE{thm}\isamarkupfalse%
\ sgd{\isacharunderscore}{\kern0pt}P{\isadigit{0}}{\isacharunderscore}{\kern0pt}thms{\isacharunderscore}{\kern0pt}re%
\isanewline%
}%
\SNIP{SIGA-Paper-Statements:thm:sgd-P0-thms-re-1}{%
\isa{\isaconst{renp}\ {\isacharparenleft}{\kern0pt}{\isasymlambda}\isabound{k}{\isachardot}{\kern0pt}\ \isaconst{prf{\isacharunderscore}{\kern0pt}derives{\isachardot}{\kern0pt}entails}\ {\isacharparenleft}{\kern0pt}\isaconst{sri{\isacharunderscore}{\kern0pt}host{\isachardot}{\kern0pt}sri{\isacharunderscore}{\kern0pt}derives}\ \isaconst{sc{\isacharunderscore}{\kern0pt}E}\ \isaconst{sc{\isacharunderscore}{\kern0pt}ar}\ {\isacharparenleft}{\kern0pt}\isaconst{sc{\isacharunderscore}{\kern0pt}ante}\ \isaconst{sc{\isacharunderscore}{\kern0pt}A{\isadigit{0}}}\ {\isacharparenleft}{\kern0pt}\isaconst{snd}\ \isaconst{sc{\isacharunderscore}{\kern0pt}P{\isadigit{0}}}{\isacharparenright}{\kern0pt}{\isacharparenright}{\kern0pt}\ {\isacharparenleft}{\kern0pt}\isaconst{sri{\isacharunderscore}{\kern0pt}tab{\isachardot}{\kern0pt}sgf{\isacharunderscore}{\kern0pt}gfix}\ \isaconst{sc{\isacharunderscore}{\kern0pt}E}\ \isaconst{sc{\isacharunderscore}{\kern0pt}ar}{\isacharparenright}{\kern0pt}\ {\isacharparenleft}{\kern0pt}{\isasymlambda}{\isacharunderscore}{\kern0pt}\ {\isacharunderscore}{\kern0pt}{\isachardot}{\kern0pt}\ {\isacharbrackleft}{\kern0pt}{\isacharbrackright}{\kern0pt}{\isacharparenright}{\kern0pt}{\isacharparenright}{\kern0pt}\ {\isasymemptyset}\ {\isacharparenleft}{\kern0pt}\isaconst{decode}\ \isabound{k}{\isacharparenright}{\kern0pt}{\isacharparenright}{\kern0pt}}%
}%
\SNIP{SIGA-Paper-Statements:thm:sgd-P0-pg-0}{%
\isakeywordONE{thm}\isamarkupfalse%
\ sgd{\isacharunderscore}{\kern0pt}P{\isadigit{0}}{\isacharunderscore}{\kern0pt}pg%
\isanewline%
}%
\SNIP{SIGA-Paper-Statements:thm:sgd-P0-pg-1}{%
\isa{\isaconst{sgm{\isacharunderscore}{\kern0pt}pg}\ {\isacharparenleft}{\kern0pt}\isaconst{fst}\ \isaconst{sc{\isacharunderscore}{\kern0pt}P{\isadigit{0}}}{\isacharparenright}{\kern0pt}\ {\isacharparenleft}{\kern0pt}\isaconst{snd}\ \isaconst{sc{\isacharunderscore}{\kern0pt}P{\isadigit{0}}}{\isacharparenright}{\kern0pt}\ \isaconst{sc{\isacharunderscore}{\kern0pt}E}\ \isaconst{sc{\isacharunderscore}{\kern0pt}ar}\ \isaconst{sc{\isacharunderscore}{\kern0pt}rk}\ {\isacharparenleft}{\kern0pt}\isaconst{sc{\isacharunderscore}{\kern0pt}ante}\ \isaconst{sc{\isacharunderscore}{\kern0pt}A{\isadigit{0}}}\ {\isacharparenleft}{\kern0pt}\isaconst{snd}\ \isaconst{sc{\isacharunderscore}{\kern0pt}P{\isadigit{0}}}{\isacharparenright}{\kern0pt}{\isacharparenright}{\kern0pt}\ {\isacharparenleft}{\kern0pt}\isaconst{sri{\isacharunderscore}{\kern0pt}tab{\isachardot}{\kern0pt}sgf{\isacharunderscore}{\kern0pt}gfix}\ \isaconst{sc{\isacharunderscore}{\kern0pt}E}\ \isaconst{sc{\isacharunderscore}{\kern0pt}ar}{\isacharparenright}{\kern0pt}}%
}%
\SNIP{SIGA-Paper-Statements:thm:sgd-P0-truths-re-0}{%
\isakeywordONE{thm}\isamarkupfalse%
\ sgd{\isacharunderscore}{\kern0pt}P{\isadigit{0}}{\isacharunderscore}{\kern0pt}truths{\isacharunderscore}{\kern0pt}re%
\isanewline%
}%
\SNIP{SIGA-Paper-Statements:thm:sgd-P0-truths-re-1}{%
\isa{\isaconst{renp}\ {\isacharparenleft}{\kern0pt}{\isasymlambda}\isabound{k}{\isachardot}{\kern0pt}\ \isaconst{wftx}\ \isaconst{sc{\isacharunderscore}{\kern0pt}E}\ {\isacharparenleft}{\kern0pt}\isaconst{decode}\ \isabound{k}{\isacharparenright}{\kern0pt}\ {\isasymand}\ {\isacharparenleft}{\kern0pt}{\isasymexists}\isabound{s}{\isachardot}{\kern0pt}\ \isaconst{sri{\isacharunderscore}{\kern0pt}tab{\isachardot}{\kern0pt}rkof}\ \isaconst{sc{\isacharunderscore}{\kern0pt}E}\ \isaconst{sc{\isacharunderscore}{\kern0pt}ar}\ {\isacharparenleft}{\kern0pt}\isaconst{sc{\isacharunderscore}{\kern0pt}ante}\ \isaconst{sc{\isacharunderscore}{\kern0pt}A{\isadigit{0}}}\ {\isacharparenleft}{\kern0pt}\isaconst{snd}\ \isaconst{sc{\isacharunderscore}{\kern0pt}P{\isadigit{0}}}{\isacharparenright}{\kern0pt}{\isacharparenright}{\kern0pt}\ {\isacharparenleft}{\kern0pt}\isaconst{prf{\isacharunderscore}{\kern0pt}derives{\isachardot}{\kern0pt}proves}\ {\isacharparenleft}{\kern0pt}\isaconst{sri{\isacharunderscore}{\kern0pt}host{\isachardot}{\kern0pt}sri{\isacharunderscore}{\kern0pt}derives}\ \isaconst{sc{\isacharunderscore}{\kern0pt}E}\ \isaconst{sc{\isacharunderscore}{\kern0pt}ar}\ {\isacharparenleft}{\kern0pt}\isaconst{sc{\isacharunderscore}{\kern0pt}ante}\ \isaconst{sc{\isacharunderscore}{\kern0pt}A{\isadigit{0}}}\ {\isacharparenleft}{\kern0pt}\isaconst{snd}\ \isaconst{sc{\isacharunderscore}{\kern0pt}P{\isadigit{0}}}{\isacharparenright}{\kern0pt}{\isacharparenright}{\kern0pt}\ {\isacharparenleft}{\kern0pt}\isaconst{sri{\isacharunderscore}{\kern0pt}tab{\isachardot}{\kern0pt}sgf{\isacharunderscore}{\kern0pt}gfix}\ \isaconst{sc{\isacharunderscore}{\kern0pt}E}\ \isaconst{sc{\isacharunderscore}{\kern0pt}ar}{\isacharparenright}{\kern0pt}\ {\isacharparenleft}{\kern0pt}{\isasymlambda}{\isacharunderscore}{\kern0pt}\ {\isacharunderscore}{\kern0pt}{\isachardot}{\kern0pt}\ {\isacharbrackleft}{\kern0pt}{\isacharbrackright}{\kern0pt}{\isacharparenright}{\kern0pt}{\isacharparenright}{\kern0pt}{\isacharparenright}{\kern0pt}\ \isabound{s}\ {\isacharparenleft}{\kern0pt}\isaconst{decode}\ \isabound{k}{\isacharparenright}{\kern0pt}\ {\isasymlbrace}\isaconst{True}{\isasymrbrace}{\isacharparenright}{\kern0pt}{\isacharparenright}{\kern0pt}}%
}%
\SNIP{SIGA-Paper-Statements:thm:sgd-P0-halting-undecided-0}{%
\isakeywordONE{thm}\isamarkupfalse%
\ sgd{\isacharunderscore}{\kern0pt}P{\isadigit{0}}{\isacharunderscore}{\kern0pt}halting{\isacharunderscore}{\kern0pt}undecided%
\isanewline%
}%
\SNIP{SIGA-Paper-Statements:thm:sgd-P0-halting-undecided-1}{%
\isa{{\isasymexists}\isabound{x}{\isachardot}{\kern0pt}\ \isabound{x}\ {\isasymin}\ {\isacharminus}{\kern0pt}\ \isaconst{diagK}\ {\isasymand}\ {\isasymnot}\ \isaconst{prf{\isacharunderscore}{\kern0pt}derives{\isachardot}{\kern0pt}entails}\ {\isacharparenleft}{\kern0pt}\isaconst{sri{\isacharunderscore}{\kern0pt}host{\isachardot}{\kern0pt}sri{\isacharunderscore}{\kern0pt}derives}\ \isaconst{sc{\isacharunderscore}{\kern0pt}E}\ \isaconst{sc{\isacharunderscore}{\kern0pt}ar}\ {\isacharparenleft}{\kern0pt}\isaconst{sc{\isacharunderscore}{\kern0pt}ante}\ \isaconst{sc{\isacharunderscore}{\kern0pt}A{\isadigit{0}}}\ {\isacharparenleft}{\kern0pt}\isaconst{snd}\ \isaconst{sc{\isacharunderscore}{\kern0pt}P{\isadigit{0}}}{\isacharparenright}{\kern0pt}{\isacharparenright}{\kern0pt}\ {\isacharparenleft}{\kern0pt}\isaconst{sri{\isacharunderscore}{\kern0pt}tab{\isachardot}{\kern0pt}sgf{\isacharunderscore}{\kern0pt}gfix}\ \isaconst{sc{\isacharunderscore}{\kern0pt}E}\ \isaconst{sc{\isacharunderscore}{\kern0pt}ar}{\isacharparenright}{\kern0pt}\ {\isacharparenleft}{\kern0pt}{\isasymlambda}{\isacharunderscore}{\kern0pt}\ {\isacharunderscore}{\kern0pt}{\isachardot}{\kern0pt}\ {\isacharbrackleft}{\kern0pt}{\isacharbrackright}{\kern0pt}{\isacharparenright}{\kern0pt}{\isacharparenright}{\kern0pt}\ {\isasymemptyset}\ {\isacharparenleft}{\kern0pt}\isactrlbold A\ \isactrlbold {\isasymcdot}\ \isaconst{ofam}\ \isabound{x}{\isacharparenright}{\kern0pt}\ {\isasymand}\ {\isasymnot}\ \isaconst{prf{\isacharunderscore}{\kern0pt}derives{\isachardot}{\kern0pt}entails}\ {\isacharparenleft}{\kern0pt}\isaconst{sri{\isacharunderscore}{\kern0pt}host{\isachardot}{\kern0pt}sri{\isacharunderscore}{\kern0pt}derives}\ \isaconst{sc{\isacharunderscore}{\kern0pt}E}\ \isaconst{sc{\isacharunderscore}{\kern0pt}ar}\ {\isacharparenleft}{\kern0pt}\isaconst{sc{\isacharunderscore}{\kern0pt}ante}\ \isaconst{sc{\isacharunderscore}{\kern0pt}A{\isadigit{0}}}\ {\isacharparenleft}{\kern0pt}\isaconst{snd}\ \isaconst{sc{\isacharunderscore}{\kern0pt}P{\isadigit{0}}}{\isacharparenright}{\kern0pt}{\isacharparenright}{\kern0pt}\ {\isacharparenleft}{\kern0pt}\isaconst{sri{\isacharunderscore}{\kern0pt}tab{\isachardot}{\kern0pt}sgf{\isacharunderscore}{\kern0pt}gfix}\ \isaconst{sc{\isacharunderscore}{\kern0pt}E}\ \isaconst{sc{\isacharunderscore}{\kern0pt}ar}{\isacharparenright}{\kern0pt}\ {\isacharparenleft}{\kern0pt}{\isasymlambda}{\isacharunderscore}{\kern0pt}\ {\isacharunderscore}{\kern0pt}{\isachardot}{\kern0pt}\ {\isacharbrackleft}{\kern0pt}{\isacharbrackright}{\kern0pt}{\isacharparenright}{\kern0pt}{\isacharparenright}{\kern0pt}\ {\isasymemptyset}\ {\isacharparenleft}{\kern0pt}\isactrlbold {\isasymnot}\isactrlbold A\ \isactrlbold {\isasymcdot}\ \isaconst{ofam}\ \isabound{x}{\isacharparenright}{\kern0pt}}%
}%
\SNIP{SIGA-Paper-Statements:thm:sgd-P0-no-biv-0}{%
\isakeywordONE{thm}\isamarkupfalse%
\ sgd{\isacharunderscore}{\kern0pt}P{\isadigit{0}}{\isacharunderscore}{\kern0pt}no{\isacharunderscore}{\kern0pt}biv%
\isanewline%
}%
\SNIP{SIGA-Paper-Statements:thm:sgd-P0-no-biv-1}{%
\isa{{\isasymexists}\isabound{x}{\isachardot}{\kern0pt}\ \isabound{x}\ {\isasymin}\ {\isacharminus}{\kern0pt}\ \isaconst{diagK}\ {\isasymand}\ {\isasymnot}\ \isaconst{prf{\isacharunderscore}{\kern0pt}derives{\isachardot}{\kern0pt}entails}\ {\isacharparenleft}{\kern0pt}\isaconst{sri{\isacharunderscore}{\kern0pt}host{\isachardot}{\kern0pt}sri{\isacharunderscore}{\kern0pt}derives}\ \isaconst{sc{\isacharunderscore}{\kern0pt}E}\ \isaconst{sc{\isacharunderscore}{\kern0pt}ar}\ {\isacharparenleft}{\kern0pt}\isaconst{sc{\isacharunderscore}{\kern0pt}ante}\ \isaconst{sc{\isacharunderscore}{\kern0pt}A{\isadigit{0}}}\ {\isacharparenleft}{\kern0pt}\isaconst{snd}\ \isaconst{sc{\isacharunderscore}{\kern0pt}P{\isadigit{0}}}{\isacharparenright}{\kern0pt}{\isacharparenright}{\kern0pt}\ {\isacharparenleft}{\kern0pt}\isaconst{sri{\isacharunderscore}{\kern0pt}tab{\isachardot}{\kern0pt}sgf{\isacharunderscore}{\kern0pt}gfix}\ \isaconst{sc{\isacharunderscore}{\kern0pt}E}\ \isaconst{sc{\isacharunderscore}{\kern0pt}ar}{\isacharparenright}{\kern0pt}\ {\isacharparenleft}{\kern0pt}{\isasymlambda}{\isacharunderscore}{\kern0pt}\ {\isacharunderscore}{\kern0pt}{\isachardot}{\kern0pt}\ {\isacharbrackleft}{\kern0pt}{\isacharbrackright}{\kern0pt}{\isacharparenright}{\kern0pt}{\isacharparenright}{\kern0pt}\ {\isasymemptyset}\ {\isacharparenleft}{\kern0pt}\isactrlbold A\ \isactrlbold {\isasymcdot}\ \isaconst{ofam}\ \isabound{x}\ \isactrlbold B{\isacharparenright}{\kern0pt}}%
}%
\SNIP{SIGA-Paper-Statements:thm:sgd-P0-ati-not-admissible-0}{%
\isakeywordONE{thm}\isamarkupfalse%
\ sgd{\isacharunderscore}{\kern0pt}P{\isadigit{0}}{\isacharunderscore}{\kern0pt}ati{\isacharunderscore}{\kern0pt}not{\isacharunderscore}{\kern0pt}admissible%
\isanewline%
}%
\SNIP{SIGA-Paper-Statements:thm:sgd-P0-ati-not-admissible-1}{%
\isa{{\isasymnot}\ {\isacharparenleft}{\kern0pt}{\isasymforall}\isabound{{\isasymGamma}}\ \isabound{u}{\isachardot}{\kern0pt}\ \isaconst{prf{\isacharunderscore}{\kern0pt}derives{\isachardot}{\kern0pt}entails}\ {\isacharparenleft}{\kern0pt}\isaconst{sri{\isacharunderscore}{\kern0pt}host{\isachardot}{\kern0pt}sri{\isacharunderscore}{\kern0pt}derives}\ \isaconst{sc{\isacharunderscore}{\kern0pt}E}\ \isaconst{sc{\isacharunderscore}{\kern0pt}ar}\ {\isacharparenleft}{\kern0pt}\isaconst{sc{\isacharunderscore}{\kern0pt}ante}\ \isaconst{sc{\isacharunderscore}{\kern0pt}A{\isadigit{0}}}\ {\isacharparenleft}{\kern0pt}\isaconst{snd}\ \isaconst{sc{\isacharunderscore}{\kern0pt}P{\isadigit{0}}}{\isacharparenright}{\kern0pt}{\isacharparenright}{\kern0pt}\ {\isacharparenleft}{\kern0pt}\isaconst{sri{\isacharunderscore}{\kern0pt}tab{\isachardot}{\kern0pt}sgf{\isacharunderscore}{\kern0pt}gfix}\ \isaconst{sc{\isacharunderscore}{\kern0pt}E}\ \isaconst{sc{\isacharunderscore}{\kern0pt}ar}{\isacharparenright}{\kern0pt}\ {\isacharparenleft}{\kern0pt}{\isasymlambda}{\isacharunderscore}{\kern0pt}\ {\isacharunderscore}{\kern0pt}{\isachardot}{\kern0pt}\ {\isacharbrackleft}{\kern0pt}{\isacharbrackright}{\kern0pt}{\isacharparenright}{\kern0pt}{\isacharparenright}{\kern0pt}\ \isabound{{\isasymGamma}}\ {\isacharparenleft}{\kern0pt}\isactrlbold A\ \isactrlbold {\isasymcdot}\ {\isacharparenleft}{\kern0pt}\isactrlbold {\isasymlambda}{\isacharparenleft}{\kern0pt}{\isacharparenleft}{\kern0pt}{\isasymupharpoonleft}\isabound{u}{\isacharparenright}{\kern0pt}\ \isactrlbold {\isasymcdot}\ \isactrlbold v\isactrlsub {\isadigit{0}}\ \isactrlbold B{\isacharparenright}{\kern0pt}{\isacharparenright}{\kern0pt}{\isacharparenright}{\kern0pt}\ {\isasymlongrightarrow}\ \isaconst{prf{\isacharunderscore}{\kern0pt}derives{\isachardot}{\kern0pt}entails}\ {\isacharparenleft}{\kern0pt}\isaconst{sri{\isacharunderscore}{\kern0pt}host{\isachardot}{\kern0pt}sri{\isacharunderscore}{\kern0pt}derives}\ \isaconst{sc{\isacharunderscore}{\kern0pt}E}\ \isaconst{sc{\isacharunderscore}{\kern0pt}ar}\ {\isacharparenleft}{\kern0pt}\isaconst{sc{\isacharunderscore}{\kern0pt}ante}\ \isaconst{sc{\isacharunderscore}{\kern0pt}A{\isadigit{0}}}\ {\isacharparenleft}{\kern0pt}\isaconst{snd}\ \isaconst{sc{\isacharunderscore}{\kern0pt}P{\isadigit{0}}}{\isacharparenright}{\kern0pt}{\isacharparenright}{\kern0pt}\ {\isacharparenleft}{\kern0pt}\isaconst{sri{\isacharunderscore}{\kern0pt}tab{\isachardot}{\kern0pt}sgf{\isacharunderscore}{\kern0pt}gfix}\ \isaconst{sc{\isacharunderscore}{\kern0pt}E}\ \isaconst{sc{\isacharunderscore}{\kern0pt}ar}{\isacharparenright}{\kern0pt}\ {\isacharparenleft}{\kern0pt}{\isasymlambda}{\isacharunderscore}{\kern0pt}\ {\isacharunderscore}{\kern0pt}{\isachardot}{\kern0pt}\ {\isacharbrackleft}{\kern0pt}{\isacharbrackright}{\kern0pt}{\isacharparenright}{\kern0pt}{\isacharparenright}{\kern0pt}\ \isabound{{\isasymGamma}}\ {\isacharparenleft}{\kern0pt}\isactrlbold A\ \isactrlbold {\isasymcdot}\ \isabound{u}\ \isactrlbold B{\isacharparenright}{\kern0pt}{\isacharparenright}{\kern0pt}}%
}%
\SNIP{SIGA-Paper-Statements:context:rga+8-0}{%
\isakeywordONE{context}\isamarkupfalse%
\ rga%
}%
\SNIP{SIGA-Paper-Statements:thm:trmWF-def-0}{%
\isakeywordONE{thm}\isamarkupfalse%
\ trmWF{\isacharunderscore}{\kern0pt}def%
\isanewline%
}%
\SNIP{SIGA-Paper-Statements:thm:trmWF-def-1}{%
\isa{\isaconst{trmWF}\ \isavar{D}\ \isavar{R}\ {\isasymequiv}\ \isactrlbold A\ \isactrlbold {\isasymcdot}\ {\isacharparenleft}{\kern0pt}\isactrlbold {\isasymlambda}{\isacharparenleft}{\kern0pt}\isactrlbold {\isasymnot}{\isacharparenleft}{\kern0pt}{\isasymupharpoonleft}\isavar{D}{\isacharparenright}{\kern0pt}\ \isactrlbold {\isasymcdot}\ \isactrlbold v\isactrlsub {\isadigit{0}}\ \isactrlbold {\isasymor}\ \isaconst{trmAcc}\ \isavar{R}\ \isactrlbold {\isasymcdot}\ \isactrlbold v\isactrlsub {\isadigit{0}}{\isacharparenright}{\kern0pt}{\isacharparenright}{\kern0pt}}%
}%
\SNIP{SIGA-Paper-Statements:thm:trmNatD-def-0}{%
\isakeywordONE{thm}\isamarkupfalse%
\ trmNatD{\isacharunderscore}{\kern0pt}def%
\isanewline%
}%
\SNIP{SIGA-Paper-Statements:thm:trmNatD-def-1}{%
\isa{\isaconst{trmNatD}\ {\isasymequiv}\ \isactrlbold {\isasymlambda}\isactrlbold v\isactrlsub {\isadigit{0}}\ \isactrlbold {\isacharequal}{\kern0pt}\ \isactrlbold v\isactrlsub {\isadigit{0}}}%
}%
\SNIP{SIGA-Paper-Statements:thm:sgf-hostG-def-0}{%
\isakeywordONE{thm}\isamarkupfalse%
\ sgf{\isacharunderscore}{\kern0pt}hostG{\isacharunderscore}{\kern0pt}def%
\isanewline%
}%
\SNIP{SIGA-Paper-Statements:thm:sgf-hostG-def-1}{%
\isa{\isaconst{sgf{\isacharunderscore}{\kern0pt}hostG}\ \isavar{slt}\ \isavar{sR}\ \isavar{E}\ \isavar{ar}\ \isavar{lv}\ \isavar{ante}\ \isavar{X}\ \isavar{bnd}\ {\isasymequiv}\ \isaconst{sri{\isacharunderscore}{\kern0pt}host}\ \isavar{slt}\ \isavar{sR}\ \isavar{E}\ \isavar{ar}\ \isavar{lv}\ \isavar{ante}\ \isavar{X}\ {\isasymand}\ \isaconst{sgf{\isacharunderscore}{\kern0pt}hostG{\isacharunderscore}{\kern0pt}axioms}\ \isavar{E}\ \isavar{ar}\ \isavar{ante}\ \isavar{X}\ \isavar{bnd}}%
}%
\SNIP{SIGA-Paper-Statements:thm:sgf-hostG-axioms-def-0}{%
\isakeywordONE{thm}\isamarkupfalse%
\ sgf{\isacharunderscore}{\kern0pt}hostG{\isacharunderscore}{\kern0pt}axioms{\isacharunderscore}{\kern0pt}def%
\isanewline%
}%
\SNIP{SIGA-Paper-Statements:thm:sgf-hostG-axioms-def-1}{%
\isa{\isaconst{sgf{\isacharunderscore}{\kern0pt}hostG{\isacharunderscore}{\kern0pt}axioms}\ \isavar{E}\ \isavar{ar}\ \isavar{ante}\ \isavar{X}\ \isavar{bnd}\ {\isasymequiv}\ {\isasymforall}\isabound{{\isasymPhi}}\ \isabound{{\isasymGamma}}\ \isabound{x}\ \isabound{i}\ \isabound{c}{\isachardot}{\kern0pt}\ \isaconst{rga{\isachardot}{\kern0pt}posP}\ {\isadigit{1}}\ \isabound{{\isasymPhi}}\ {\isasymlongrightarrow}\ \isaconst{prf{\isacharunderscore}{\kern0pt}derives{\isachardot}{\kern0pt}entails}\ {\isacharparenleft}{\kern0pt}\isaconst{sri{\isacharunderscore}{\kern0pt}host{\isachardot}{\kern0pt}sri{\isacharunderscore}{\kern0pt}derives}\ \isavar{E}\ \isavar{ar}\ \isavar{ante}\ \isavar{X}\ \isavar{bnd}{\isacharparenright}{\kern0pt}\ \isabound{{\isasymGamma}}\ {\isacharparenleft}{\kern0pt}\isaconst{gigc{\isachardot}{\kern0pt}trmApp}\ {\isacharparenleft}{\kern0pt}\isaconst{rga{\isachardot}{\kern0pt}trmGfix}\ \isabound{{\isasymPhi}}{\isacharparenright}{\kern0pt}\ \isabound{x}{\isacharparenright}{\kern0pt}\ {\isasymlongrightarrow}\ \isaconst{prf{\isacharunderscore}{\kern0pt}derives{\isachardot}{\kern0pt}entails}\ {\isacharparenleft}{\kern0pt}\isaconst{sri{\isacharunderscore}{\kern0pt}host{\isachardot}{\kern0pt}sri{\isacharunderscore}{\kern0pt}derives}\ \isavar{E}\ \isavar{ar}\ \isavar{ante}\ \isavar{X}\ \isavar{bnd}{\isacharparenright}{\kern0pt}\ {\isacharparenleft}{\kern0pt}\isaconst{gigc{\isachardot}{\kern0pt}trmNat}\ {\isacharparenleft}{\kern0pt}\isaconst{trmVar}\ \isabound{i}{\isacharparenright}{\kern0pt}\ {\isasymtriangleright}\ \isaconst{gigc{\isachardot}{\kern0pt}bsub}\ {\isacharparenleft}{\kern0pt}\isaconst{trmVar}\ \isabound{i}{\isacharparenright}{\kern0pt}\ {\isacharparenleft}{\kern0pt}\isaconst{rga{\isachardot}{\kern0pt}asub}\ {\isacharparenleft}{\kern0pt}\isactrlbold {\isasymlambda}\isabound{c}{\isacharparenright}{\kern0pt}\ \isabound{{\isasymPhi}}{\isacharparenright}{\kern0pt}\ {\isasymtriangleright}\ \isabound{{\isasymGamma}}{\isacharparenright}{\kern0pt}\ {\isacharparenleft}{\kern0pt}\isaconst{gigc{\isachardot}{\kern0pt}bsub}\ {\isacharparenleft}{\kern0pt}\isaconst{trmVar}\ \isabound{i}{\isacharparenright}{\kern0pt}\ \isabound{c}{\isacharparenright}{\kern0pt}\ {\isasymlongrightarrow}\ \isaconst{prf{\isacharunderscore}{\kern0pt}derives{\isachardot}{\kern0pt}entails}\ {\isacharparenleft}{\kern0pt}\isaconst{sri{\isacharunderscore}{\kern0pt}host{\isachardot}{\kern0pt}sri{\isacharunderscore}{\kern0pt}derives}\ \isavar{E}\ \isavar{ar}\ \isavar{ante}\ \isavar{X}\ \isavar{bnd}{\isacharparenright}{\kern0pt}\ \isabound{{\isasymGamma}}\ {\isacharparenleft}{\kern0pt}\isaconst{gigc{\isachardot}{\kern0pt}trmNat}\ \isabound{x}{\isacharparenright}{\kern0pt}\ {\isasymlongrightarrow}\ \isaconst{gigc{\isachardot}{\kern0pt}wft}\ \isabound{{\isasymPhi}}\ {\isasymlongrightarrow}\ \isaconst{gigc{\isachardot}{\kern0pt}wftx}\ \isavar{E}\ \isabound{c}\ {\isasymlongrightarrow}\ {\isasymnot}\ \isaconst{free}\ \isabound{i}\ \isabound{{\isasymGamma}}\ {\isasymlongrightarrow}\ {\isasymnot}\ \isaconst{free}\ \isabound{i}\ {\isacharparenleft}{\kern0pt}\isactrlbold {\isasymlambda}\isabound{c}{\isacharparenright}{\kern0pt}\ {\isasymlongrightarrow}\ {\isasymnot}\ \isaconst{free}\ \isabound{i}\ {\isacharparenleft}{\kern0pt}\isactrlbold {\isasymlambda}{\isacharparenleft}{\kern0pt}\isactrlbold {\isasymlambda}\isabound{{\isasymPhi}}{\isacharparenright}{\kern0pt}{\isacharparenright}{\kern0pt}\ {\isasymlongrightarrow}\ \isaconst{prf{\isacharunderscore}{\kern0pt}derives{\isachardot}{\kern0pt}entails}\ {\isacharparenleft}{\kern0pt}\isaconst{sri{\isacharunderscore}{\kern0pt}host{\isachardot}{\kern0pt}sri{\isacharunderscore}{\kern0pt}derives}\ \isavar{E}\ \isavar{ar}\ \isavar{ante}\ \isavar{X}\ \isavar{bnd}{\isacharparenright}{\kern0pt}\ \isabound{{\isasymGamma}}\ {\isacharparenleft}{\kern0pt}\isaconst{gigc{\isachardot}{\kern0pt}bsub}\ \isabound{x}\ \isabound{c}{\isacharparenright}{\kern0pt}}%
}%
\SNIP{SIGA-Paper-Statements:thm:sgf-hostG0-def-0}{%
\isakeywordONE{thm}\isamarkupfalse%
\ sgf{\isacharunderscore}{\kern0pt}hostG{\isadigit{0}}{\isacharunderscore}{\kern0pt}def%
\isanewline%
}%
\SNIP{SIGA-Paper-Statements:thm:sgf-hostG0-def-1}{%
\isa{\isaconst{sgf{\isacharunderscore}{\kern0pt}hostG{\isadigit{0}}}\ \isavar{slt}\ \isavar{sR}\ \isavar{E}\ \isavar{ar}\ \isavar{lv}\ \isavar{ante}\ \isavar{X}\ {\isasymequiv}\ \isaconst{sgf{\isacharunderscore}{\kern0pt}hostG}\ \isavar{slt}\ \isavar{sR}\ \isavar{E}\ \isavar{ar}\ \isavar{lv}\ \isavar{ante}\ \isavar{X}\ {\isacharparenleft}{\kern0pt}{\isasymlambda}{\isacharunderscore}{\kern0pt}\ {\isacharunderscore}{\kern0pt}{\isachardot}{\kern0pt}\ {\isacharbrackleft}{\kern0pt}{\isacharbrackright}{\kern0pt}{\isacharparenright}{\kern0pt}}%
}%
\SNIP{SIGA-Paper-Statements:context:sri-host+2-0}{%
\isakeywordONE{context}\isamarkupfalse%
\ sri{\isacharunderscore}{\kern0pt}host%
}%
\SNIP{SIGA-Paper-Statements:thm:sgv-entR-def-0}{%
\isakeywordONE{thm}\isamarkupfalse%
\ sgv{\isacharunderscore}{\kern0pt}entR{\isacharunderscore}{\kern0pt}def%
\isanewline%
}%
\SNIP{SIGA-Paper-Statements:thm:sgv-entR-def-1}{%
\isa{\isaconst{sgv{\isacharunderscore}{\kern0pt}entR}\ \isavar{{\isasymGamma}}\ \isavar{c}\ {\isacharequal}{\kern0pt}\ {\isacharparenleft}{\kern0pt}\isavar{{\isasymGamma}}\ {\isasymturnstile}\ \isavar{c}\ {\isasymand}\ \isaconst{wft}\ \isavar{c}{\isacharparenright}{\kern0pt}}%
}%
\SNIP{SIGA-Paper-Statements:context:sgv-exG-0}{%
\isakeywordONE{context}\isamarkupfalse%
\ sgv{\isacharunderscore}{\kern0pt}exG%
}%
\SNIP{SIGA-Paper-Statements:thm:sgv-WF-gamma0-0}{%
\isakeywordONE{thm}\isamarkupfalse%
\ sgv{\isacharunderscore}{\kern0pt}WF{\isacharunderscore}{\kern0pt}gamma{\isadigit{0}}%
\isanewline%
}%
\SNIP{SIGA-Paper-Statements:thm:sgv-WF-gamma0-1}{%
\isa{{\isasymemptyset}\ {\isasymturnstile}\ \isaconst{trmWF}\ \isaconst{trmNatD}\ \isaconst{vOp}}%
}%
\SNIP{SIGA-Paper-Statements:context:sgv-ex-0}{%
\isakeywordONE{context}\isamarkupfalse%
\ sgv{\isacharunderscore}{\kern0pt}ex%
}%
\SNIP{SIGA-Paper-Statements:thm:sgv-WF-gamma0+1-0}{%
\isakeywordONE{thm}\isamarkupfalse%
\ sgv{\isacharunderscore}{\kern0pt}WF{\isacharunderscore}{\kern0pt}gamma{\isadigit{0}}%
\isanewline%
}%
\SNIP{SIGA-Paper-Statements:thm:sgv-WF-gamma0+1-1}{%
\isa{{\isasymemptyset}\ {\isasymturnstile}\ \isaconst{trmWF}\ \isaconst{trmNatD}\ \isaconst{vOp}}%
}%
\SNIP{SIGA-Paper-Statements:context:rga+9-0}{%
\isakeywordONE{context}\isamarkupfalse%
\ rga%
}%
\SNIP{SIGA-Paper-Statements:thm:sgv-T1-WF-0}{%
\isakeywordONE{thm}\isamarkupfalse%
\ sgv{\isacharunderscore}{\kern0pt}T{\isadigit{1}}{\isacharunderscore}{\kern0pt}WF%
\isanewline%
}%
\SNIP{SIGA-Paper-Statements:thm:sgv-T1-WF-1}{%
\isa{\isaconst{prf{\isacharunderscore}{\kern0pt}derives{\isachardot}{\kern0pt}entails}\ {\isacharparenleft}{\kern0pt}\isaconst{sri{\isacharunderscore}{\kern0pt}host{\isachardot}{\kern0pt}sri{\isacharunderscore}{\kern0pt}derives}\ {\isacharbraceleft}{\kern0pt}{\isadigit{1}}{\isadigit{0}}{\isacharbraceright}{\kern0pt}\ {\isacharparenleft}{\kern0pt}{\isasymlambda}{\isacharunderscore}{\kern0pt}{\isachardot}{\kern0pt}\ {\isadigit{1}}{\isacharparenright}{\kern0pt}\ \isaconst{sgv{\isacharunderscore}{\kern0pt}ante}\ {\isacharparenleft}{\kern0pt}\isaconst{sri{\isacharunderscore}{\kern0pt}tab{\isachardot}{\kern0pt}sgf{\isacharunderscore}{\kern0pt}gfix}\ {\isacharbraceleft}{\kern0pt}{\isadigit{1}}{\isadigit{0}}{\isacharbraceright}{\kern0pt}\ {\isacharparenleft}{\kern0pt}{\isasymlambda}{\isacharunderscore}{\kern0pt}{\isachardot}{\kern0pt}\ {\isadigit{1}}{\isacharparenright}{\kern0pt}{\isacharparenright}{\kern0pt}\ {\isacharparenleft}{\kern0pt}{\isasymlambda}{\isacharunderscore}{\kern0pt}\ {\isacharunderscore}{\kern0pt}{\isachardot}{\kern0pt}\ {\isacharbrackleft}{\kern0pt}{\isacharbrackright}{\kern0pt}{\isacharparenright}{\kern0pt}{\isacharparenright}{\kern0pt}\ {\isasymemptyset}\ {\isacharparenleft}{\kern0pt}\isaconst{trmWF}\ \isaconst{trmNatD}\ \isaconst{vOp}{\isacharparenright}{\kern0pt}}%
}%
\SNIP{SIGA-Paper-Statements:thm:sgv-T1-WF'-0}{%
\isakeywordONE{thm}\isamarkupfalse%
\ sgv{\isacharunderscore}{\kern0pt}T{\isadigit{1}}{\isacharunderscore}{\kern0pt}WF{\isacharprime}{\kern0pt}%
\isanewline%
}%
\SNIP{SIGA-Paper-Statements:thm:sgv-T1-WF'-1}{%
\isa{\isaconst{prf{\isacharunderscore}{\kern0pt}derives{\isachardot}{\kern0pt}entails}\ {\isacharparenleft}{\kern0pt}\isaconst{sri{\isacharunderscore}{\kern0pt}host{\isachardot}{\kern0pt}sri{\isacharunderscore}{\kern0pt}derives}\ {\isacharbraceleft}{\kern0pt}{\isadigit{1}}{\isadigit{0}}{\isacharbraceright}{\kern0pt}\ {\isacharparenleft}{\kern0pt}{\isasymlambda}{\isacharunderscore}{\kern0pt}{\isachardot}{\kern0pt}\ {\isadigit{1}}{\isacharparenright}{\kern0pt}\ \isaconst{sgv{\isacharunderscore}{\kern0pt}ante}\ {\isacharparenleft}{\kern0pt}\isaconst{sri{\isacharunderscore}{\kern0pt}tab{\isachardot}{\kern0pt}sgf{\isacharunderscore}{\kern0pt}gfix}\ {\isacharbraceleft}{\kern0pt}{\isadigit{1}}{\isadigit{0}}{\isacharbraceright}{\kern0pt}\ {\isacharparenleft}{\kern0pt}{\isasymlambda}{\isacharunderscore}{\kern0pt}{\isachardot}{\kern0pt}\ {\isadigit{1}}{\isacharparenright}{\kern0pt}{\isacharparenright}{\kern0pt}\ {\isacharparenleft}{\kern0pt}{\isasymlambda}{\isacharunderscore}{\kern0pt}\ {\isacharunderscore}{\kern0pt}{\isachardot}{\kern0pt}\ {\isacharbrackleft}{\kern0pt}{\isacharbrackright}{\kern0pt}{\isacharparenright}{\kern0pt}{\isacharparenright}{\kern0pt}\ {\isasymemptyset}\ {\isacharparenleft}{\kern0pt}\isaconst{trmWF}\ \isaconst{trmNatD}\ \isaconst{vOp}{\isacharparenright}{\kern0pt}}%
}%
\SNIP{SIGA-Paper-Statements:thm:sgv-separation-0}{%
\isakeywordONE{thm}\isamarkupfalse%
\ sgv{\isacharunderscore}{\kern0pt}separation%
\isanewline%
}%
\SNIP{SIGA-Paper-Statements:thm:sgv-separation-1}{%
\isa{\isaconst{prf{\isacharunderscore}{\kern0pt}derives{\isachardot}{\kern0pt}entails}\ {\isacharparenleft}{\kern0pt}\isaconst{sri{\isacharunderscore}{\kern0pt}host{\isachardot}{\kern0pt}sri{\isacharunderscore}{\kern0pt}derives}\ {\isacharbraceleft}{\kern0pt}{\isadigit{1}}{\isadigit{0}}{\isacharbraceright}{\kern0pt}\ {\isacharparenleft}{\kern0pt}{\isasymlambda}{\isacharunderscore}{\kern0pt}{\isachardot}{\kern0pt}\ {\isadigit{1}}{\isacharparenright}{\kern0pt}\ \isaconst{sgv{\isacharunderscore}{\kern0pt}ante}\ {\isacharparenleft}{\kern0pt}\isaconst{sri{\isacharunderscore}{\kern0pt}tab{\isachardot}{\kern0pt}sgf{\isacharunderscore}{\kern0pt}gfix}\ {\isacharbraceleft}{\kern0pt}{\isadigit{1}}{\isadigit{0}}{\isacharbraceright}{\kern0pt}\ {\isacharparenleft}{\kern0pt}{\isasymlambda}{\isacharunderscore}{\kern0pt}{\isachardot}{\kern0pt}\ {\isadigit{1}}{\isacharparenright}{\kern0pt}{\isacharparenright}{\kern0pt}\ {\isacharparenleft}{\kern0pt}{\isasymlambda}{\isacharunderscore}{\kern0pt}\ {\isacharunderscore}{\kern0pt}{\isachardot}{\kern0pt}\ {\isacharbrackleft}{\kern0pt}{\isacharbrackright}{\kern0pt}{\isacharparenright}{\kern0pt}{\isacharparenright}{\kern0pt}\ {\isasymemptyset}\ {\isacharparenleft}{\kern0pt}\isaconst{trmWF}\ \isaconst{trmNatD}\ \isaconst{vOp}{\isacharparenright}{\kern0pt}\ {\isasymand}\ {\isasymnot}\ \isaconst{prf{\isacharunderscore}{\kern0pt}derives{\isachardot}{\kern0pt}entails}\ \isaconst{gi{\isachardot}{\kern0pt}derives}\ {\isasymemptyset}\ {\isacharparenleft}{\kern0pt}\isaconst{trmWF}\ \isaconst{trmNatD}\ \isaconst{vOp}{\isacharparenright}{\kern0pt}\ {\isasymand}\ {\isacharparenleft}{\kern0pt}{\isasymforall}\isabound{{\isasymGamma}}\ \isabound{c}{\isachardot}{\kern0pt}\ \isaconst{prf{\isacharunderscore}{\kern0pt}derives{\isachardot}{\kern0pt}entails}\ \isaconst{gi{\isachardot}{\kern0pt}derives}\ \isabound{{\isasymGamma}}\ \isabound{c}\ {\isasymlongrightarrow}\ \isaconst{prf{\isacharunderscore}{\kern0pt}derives{\isachardot}{\kern0pt}entails}\ {\isacharparenleft}{\kern0pt}\isaconst{sri{\isacharunderscore}{\kern0pt}host{\isachardot}{\kern0pt}sri{\isacharunderscore}{\kern0pt}derives}\ {\isacharbraceleft}{\kern0pt}{\isadigit{1}}{\isadigit{0}}{\isacharbraceright}{\kern0pt}\ {\isacharparenleft}{\kern0pt}{\isasymlambda}{\isacharunderscore}{\kern0pt}{\isachardot}{\kern0pt}\ {\isadigit{1}}{\isacharparenright}{\kern0pt}\ \isaconst{sgv{\isacharunderscore}{\kern0pt}ante}\ {\isacharparenleft}{\kern0pt}\isaconst{sri{\isacharunderscore}{\kern0pt}tab{\isachardot}{\kern0pt}sgf{\isacharunderscore}{\kern0pt}gfix}\ {\isacharbraceleft}{\kern0pt}{\isadigit{1}}{\isadigit{0}}{\isacharbraceright}{\kern0pt}\ {\isacharparenleft}{\kern0pt}{\isasymlambda}{\isacharunderscore}{\kern0pt}{\isachardot}{\kern0pt}\ {\isadigit{1}}{\isacharparenright}{\kern0pt}{\isacharparenright}{\kern0pt}\ {\isacharparenleft}{\kern0pt}{\isasymlambda}{\isacharunderscore}{\kern0pt}\ {\isacharunderscore}{\kern0pt}{\isachardot}{\kern0pt}\ {\isacharbrackleft}{\kern0pt}{\isacharbrackright}{\kern0pt}{\isacharparenright}{\kern0pt}{\isacharparenright}{\kern0pt}\ \isabound{{\isasymGamma}}\ \isabound{c}{\isacharparenright}{\kern0pt}}%
}%
\SNIP{SIGA-Paper-Statements:thm:sgv-iga-incl-tab-0}{%
\isakeywordONE{thm}\isamarkupfalse%
\ sgv{\isacharunderscore}{\kern0pt}iga{\isacharunderscore}{\kern0pt}incl{\isacharunderscore}{\kern0pt}tab%
\isanewline%
}%
\SNIP{SIGA-Paper-Statements:thm:sgv-iga-incl-tab-1}{%
\isa{{\isasymlbrakk}\isaconst{sri{\isacharunderscore}{\kern0pt}tab}\ \isavar{slt}\ \isavar{sR}\ \isavar{E}\ \isavar{ar}\ \isavar{lv}\ \isavar{ante}{\isacharsemicolon}{\kern0pt}\ \isaconst{prf{\isacharunderscore}{\kern0pt}derives{\isachardot}{\kern0pt}entails}\ \isaconst{gi{\isachardot}{\kern0pt}derives}\ \isavar{{\isasymGamma}}\ \isavar{c}{\isasymrbrakk}\ {\isasymLongrightarrow}\ \isaconst{prf{\isacharunderscore}{\kern0pt}derives{\isachardot}{\kern0pt}entails}\ {\isacharparenleft}{\kern0pt}\isaconst{sri{\isacharunderscore}{\kern0pt}host{\isachardot}{\kern0pt}sri{\isacharunderscore}{\kern0pt}derives}\ \isavar{E}\ \isavar{ar}\ \isavar{ante}\ {\isacharparenleft}{\kern0pt}\isaconst{sri{\isacharunderscore}{\kern0pt}tab{\isachardot}{\kern0pt}sgf{\isacharunderscore}{\kern0pt}gfix}\ \isavar{E}\ \isavar{ar}{\isacharparenright}{\kern0pt}\ \isavar{bnd}{\isacharparenright}{\kern0pt}\ \isavar{{\isasymGamma}}\ \isavar{c}}%
}%
\SNIP{SIGA-Paper-Statements:thm:sgv-tables-separation-0}{%
\isakeywordONE{thm}\isamarkupfalse%
\ sgv{\isacharunderscore}{\kern0pt}tables{\isacharunderscore}{\kern0pt}separation%
\isanewline%
}%
\SNIP{SIGA-Paper-Statements:thm:sgv-tables-separation-1}{%
\isa{\isaconst{prf{\isacharunderscore}{\kern0pt}derives{\isachardot}{\kern0pt}entails}\ {\isacharparenleft}{\kern0pt}\isaconst{sri{\isacharunderscore}{\kern0pt}host{\isachardot}{\kern0pt}sri{\isacharunderscore}{\kern0pt}derives}\ {\isacharbraceleft}{\kern0pt}{\isadigit{1}}{\isadigit{0}}{\isacharbraceright}{\kern0pt}\ {\isacharparenleft}{\kern0pt}{\isasymlambda}{\isacharunderscore}{\kern0pt}{\isachardot}{\kern0pt}\ {\isadigit{1}}{\isacharparenright}{\kern0pt}\ \isaconst{sgv{\isacharunderscore}{\kern0pt}ante}\ {\isacharparenleft}{\kern0pt}\isaconst{sri{\isacharunderscore}{\kern0pt}tab{\isachardot}{\kern0pt}sgf{\isacharunderscore}{\kern0pt}gfix}\ {\isacharbraceleft}{\kern0pt}{\isadigit{1}}{\isadigit{0}}{\isacharbraceright}{\kern0pt}\ {\isacharparenleft}{\kern0pt}{\isasymlambda}{\isacharunderscore}{\kern0pt}{\isachardot}{\kern0pt}\ {\isadigit{1}}{\isacharparenright}{\kern0pt}{\isacharparenright}{\kern0pt}\ {\isacharparenleft}{\kern0pt}{\isasymlambda}{\isacharunderscore}{\kern0pt}\ {\isacharunderscore}{\kern0pt}{\isachardot}{\kern0pt}\ {\isacharbrackleft}{\kern0pt}{\isacharbrackright}{\kern0pt}{\isacharparenright}{\kern0pt}{\isacharparenright}{\kern0pt}\ {\isasymemptyset}\ {\isacharparenleft}{\kern0pt}\isaconst{trmWF}\ \isaconst{trmNatD}\ \isaconst{vOp}{\isacharparenright}{\kern0pt}\ {\isasymand}\ {\isasymnot}\ \isaconst{prf{\isacharunderscore}{\kern0pt}derives{\isachardot}{\kern0pt}entails}\ {\isacharparenleft}{\kern0pt}\isaconst{sri{\isacharunderscore}{\kern0pt}host{\isachardot}{\kern0pt}sri{\isacharunderscore}{\kern0pt}derives}\ {\isacharbraceleft}{\kern0pt}{\isacharbraceright}{\kern0pt}\ \isavar{ar}\ \isavar{ante}\ {\isacharparenleft}{\kern0pt}\isaconst{sri{\isacharunderscore}{\kern0pt}tab{\isachardot}{\kern0pt}sgf{\isacharunderscore}{\kern0pt}gfix}\ {\isacharbraceleft}{\kern0pt}{\isacharbraceright}{\kern0pt}\ \isavar{ar}{\isacharparenright}{\kern0pt}\ {\isacharparenleft}{\kern0pt}{\isasymlambda}{\isacharunderscore}{\kern0pt}\ {\isacharunderscore}{\kern0pt}{\isachardot}{\kern0pt}\ {\isacharbrackleft}{\kern0pt}{\isacharbrackright}{\kern0pt}{\isacharparenright}{\kern0pt}{\isacharparenright}{\kern0pt}\ {\isasymemptyset}\ {\isacharparenleft}{\kern0pt}\isaconst{trmWF}\ \isaconst{trmNatD}\ \isaconst{vOp}{\isacharparenright}{\kern0pt}\ {\isasymand}\ {\isacharparenleft}{\kern0pt}{\isasymforall}\isabound{{\isasymGamma}}\ \isabound{c}{\isachardot}{\kern0pt}\ \isaconst{prf{\isacharunderscore}{\kern0pt}derives{\isachardot}{\kern0pt}entails}\ {\isacharparenleft}{\kern0pt}\isaconst{sri{\isacharunderscore}{\kern0pt}host{\isachardot}{\kern0pt}sri{\isacharunderscore}{\kern0pt}derives}\ {\isacharbraceleft}{\kern0pt}{\isacharbraceright}{\kern0pt}\ \isavar{ar}\ \isavar{ante}\ {\isacharparenleft}{\kern0pt}\isaconst{sri{\isacharunderscore}{\kern0pt}tab{\isachardot}{\kern0pt}sgf{\isacharunderscore}{\kern0pt}gfix}\ {\isacharbraceleft}{\kern0pt}{\isacharbraceright}{\kern0pt}\ \isavar{ar}{\isacharparenright}{\kern0pt}\ {\isacharparenleft}{\kern0pt}{\isasymlambda}{\isacharunderscore}{\kern0pt}\ {\isacharunderscore}{\kern0pt}{\isachardot}{\kern0pt}\ {\isacharbrackleft}{\kern0pt}{\isacharbrackright}{\kern0pt}{\isacharparenright}{\kern0pt}{\isacharparenright}{\kern0pt}\ \isabound{{\isasymGamma}}\ \isabound{c}\ {\isasymlongrightarrow}\ \isaconst{prf{\isacharunderscore}{\kern0pt}derives{\isachardot}{\kern0pt}entails}\ {\isacharparenleft}{\kern0pt}\isaconst{sri{\isacharunderscore}{\kern0pt}host{\isachardot}{\kern0pt}sri{\isacharunderscore}{\kern0pt}derives}\ {\isacharbraceleft}{\kern0pt}{\isadigit{1}}{\isadigit{0}}{\isacharbraceright}{\kern0pt}\ {\isacharparenleft}{\kern0pt}{\isasymlambda}{\isacharunderscore}{\kern0pt}{\isachardot}{\kern0pt}\ {\isadigit{1}}{\isacharparenright}{\kern0pt}\ \isaconst{sgv{\isacharunderscore}{\kern0pt}ante}\ {\isacharparenleft}{\kern0pt}\isaconst{sri{\isacharunderscore}{\kern0pt}tab{\isachardot}{\kern0pt}sgf{\isacharunderscore}{\kern0pt}gfix}\ {\isacharbraceleft}{\kern0pt}{\isadigit{1}}{\isadigit{0}}{\isacharbraceright}{\kern0pt}\ {\isacharparenleft}{\kern0pt}{\isasymlambda}{\isacharunderscore}{\kern0pt}{\isachardot}{\kern0pt}\ {\isadigit{1}}{\isacharparenright}{\kern0pt}{\isacharparenright}{\kern0pt}\ {\isacharparenleft}{\kern0pt}{\isasymlambda}{\isacharunderscore}{\kern0pt}\ {\isacharunderscore}{\kern0pt}{\isachardot}{\kern0pt}\ {\isacharbrackleft}{\kern0pt}{\isacharbrackright}{\kern0pt}{\isacharparenright}{\kern0pt}{\isacharparenright}{\kern0pt}\ \isabound{{\isasymGamma}}\ \isabound{c}{\isacharparenright}{\kern0pt}}%
}%
\SNIP{SIGA-Paper-Statements:context:gi-0}{%
\isakeywordONE{context}\isamarkupfalse%
\ gi%
}%
\SNIP{SIGA-Paper-Statements:thm:gi-not-WF-gamma0-0}{%
\isakeywordONE{thm}\isamarkupfalse%
\ gi{\isacharunderscore}{\kern0pt}not{\isacharunderscore}{\kern0pt}WF{\isacharunderscore}{\kern0pt}gamma{\isadigit{0}}%
\isanewline%
}%
\SNIP{SIGA-Paper-Statements:thm:gi-not-WF-gamma0-1}{%
\isa{{\isasymnot}\ {\isasymemptyset}\ {\isasymturnstile}\ \isaconst{rga{\isachardot}{\kern0pt}trmWF}\ \isaconst{rga{\isachardot}{\kern0pt}trmNatD}\ \isaconst{rga{\isachardot}{\kern0pt}vOp}}%
}%
\SNIP{SIGA-Paper-Statements:context:rga+10-0}{%
\isakeywordONE{context}\isamarkupfalse%
\ rga%
}%
\SNIP{SIGA-Paper-Statements:thm:sgb-ante-def-0}{%
\isakeywordONE{thm}\isamarkupfalse%
\ sgb{\isacharunderscore}{\kern0pt}ante{\isacharunderscore}{\kern0pt}def%
\isanewline%
}%
\SNIP{SIGA-Paper-Statements:thm:sgb-ante-def-1}{%
\isa{\isaconst{sgb{\isacharunderscore}{\kern0pt}ante}\ \isavar{k}\ \isavar{ts}\ {\isasymequiv}\ if\ \isavar{k}\ {\isacharequal}{\kern0pt}\ {\isadigit{1}}{\isadigit{0}}\ then\ \isaconst{bAcc}\ \isactrlbold {\isasymcdot}\ \isaconst{hd}\ \isavar{ts}\ else\ \isaconst{bR{\isadigit{1}}}\ \isactrlbold {\isasymcdot}\ {\isacharparenleft}{\kern0pt}\isavar{ts}\ {\isacharbang}{\kern0pt}\ {\isadigit{1}}{\isacharparenright}{\kern0pt}\ \isactrlbold {\isasymcdot}\ {\isacharparenleft}{\kern0pt}\isavar{ts}\ {\isacharbang}{\kern0pt}\ {\isadigit{0}}{\isacharparenright}{\kern0pt}}%
}%
\SNIP{SIGA-Paper-Statements:thm:sgb-ar-def-0}{%
\isakeywordONE{thm}\isamarkupfalse%
\ sgb{\isacharunderscore}{\kern0pt}ar{\isacharunderscore}{\kern0pt}def%
\isanewline%
}%
\SNIP{SIGA-Paper-Statements:thm:sgb-ar-def-1}{%
\isa{\isaconst{sgb{\isacharunderscore}{\kern0pt}ar}\ \isavar{k}\ {\isasymequiv}\ if\ \isavar{k}\ {\isacharequal}{\kern0pt}\ {\isadigit{1}}{\isadigit{0}}\ then\ {\isadigit{1}}\ else\ {\isadigit{2}}}%
}%
\SNIP{SIGA-Paper-Statements:thm:sgb-ex-def-0}{%
\isakeywordONE{thm}\isamarkupfalse%
\ sgb{\isacharunderscore}{\kern0pt}ex{\isacharunderscore}{\kern0pt}def%
\isanewline%
}%
\SNIP{SIGA-Paper-Statements:thm:sgb-ex-def-1}{%
\isa{\isaconst{sgb{\isacharunderscore}{\kern0pt}ex}\ \isavar{slt}\ \isavar{sR}\ \isavar{E}\ \isavar{ar}\ \isavar{lv}\ \isavar{ante}\ \isavar{kA}\ \isavar{kR}\ {\isasymequiv}\ \isaconst{sgf{\isacharunderscore}{\kern0pt}host{\isadigit{0}}}\ \isavar{slt}\ \isavar{sR}\ \isavar{E}\ \isavar{ar}\ \isavar{lv}\ \isavar{ante}\ {\isasymand}\ \isaconst{sgb{\isacharunderscore}{\kern0pt}ex{\isacharunderscore}{\kern0pt}axioms}\ \isavar{E}\ \isavar{ar}\ \isavar{ante}\ \isavar{kA}\ \isavar{kR}}%
}%
\SNIP{SIGA-Paper-Statements:thm:sgb-ex-axioms-def-0}{%
\isakeywordONE{thm}\isamarkupfalse%
\ sgb{\isacharunderscore}{\kern0pt}ex{\isacharunderscore}{\kern0pt}axioms{\isacharunderscore}{\kern0pt}def%
\isanewline%
}%
\SNIP{SIGA-Paper-Statements:thm:sgb-ex-axioms-def-1}{%
\isa{\isaconst{sgb{\isacharunderscore}{\kern0pt}ex{\isacharunderscore}{\kern0pt}axioms}\ \isavar{E}\ \isavar{ar}\ \isavar{ante}\ \isavar{kA}\ \isavar{kR}\ {\isasymequiv}\ {\isacharparenleft}{\kern0pt}\isavar{kA}\ {\isasymin}\ \isavar{E}\ {\isasymand}\ \isavar{ar}\ \isavar{kA}\ {\isacharequal}{\kern0pt}\ {\isadigit{1}}\ {\isasymand}\ {\isacharparenleft}{\kern0pt}{\isasymforall}\isabound{d}{\isachardot}{\kern0pt}\ \isavar{ante}\ \isavar{kA}\ {\isacharbrackleft}{\kern0pt}\isabound{d}{\isacharbrackright}{\kern0pt}\ {\isacharequal}{\kern0pt}\ \isaconst{gigc{\isachardot}{\kern0pt}trmApp}\ \isaconst{rga{\isachardot}{\kern0pt}bAcc}\ \isabound{d}{\isacharparenright}{\kern0pt}{\isacharparenright}{\kern0pt}\ {\isasymand}\ \isavar{kR}\ {\isasymin}\ \isavar{E}\ {\isasymand}\ \isavar{ar}\ \isavar{kR}\ {\isacharequal}{\kern0pt}\ {\isadigit{2}}\ {\isasymand}\ {\isacharparenleft}{\kern0pt}{\isasymforall}\isabound{x}\ \isabound{j}{\isachardot}{\kern0pt}\ \isavar{ante}\ \isavar{kR}\ {\isacharbrackleft}{\kern0pt}\isabound{x}{\isacharcomma}{\kern0pt}\ \isabound{j}{\isacharbrackright}{\kern0pt}\ {\isacharequal}{\kern0pt}\ \isaconst{gigc{\isachardot}{\kern0pt}trmApp}\ {\isacharparenleft}{\kern0pt}\isaconst{gigc{\isachardot}{\kern0pt}trmApp}\ \isaconst{rga{\isachardot}{\kern0pt}bR{\isadigit{1}}}\ \isabound{j}{\isacharparenright}{\kern0pt}\ \isabound{x}{\isacharparenright}{\kern0pt}}%
}%
\SNIP{SIGA-Paper-Statements:context:sgb-ex-0}{%
\isakeywordONE{context}\isamarkupfalse%
\ sgb{\isacharunderscore}{\kern0pt}ex%
}%
\SNIP{SIGA-Paper-Statements:thm:sgb-WF-bh-0}{%
\isakeywordONE{thm}\isamarkupfalse%
\ sgb{\isacharunderscore}{\kern0pt}WF{\isacharunderscore}{\kern0pt}bh%
\isanewline%
}%
\SNIP{SIGA-Paper-Statements:thm:sgb-WF-bh-1}{%
\isa{{\isasymemptyset}\ {\isasymturnstile}\ \isaconst{trmWF}\ \isaconst{trmNatD}\ \isaconst{bOpC}}%
}%
\SNIP{SIGA-Paper-Statements:context:rga+11-0}{%
\isakeywordONE{context}\isamarkupfalse%
\ rga%
}%
\SNIP{SIGA-Paper-Statements:thm:sgb-T-WF-0}{%
\isakeywordONE{thm}\isamarkupfalse%
\ sgb{\isacharunderscore}{\kern0pt}T{\isacharunderscore}{\kern0pt}WF%
\isanewline%
}%
\SNIP{SIGA-Paper-Statements:thm:sgb-T-WF-1}{%
\isa{\isaconst{prf{\isacharunderscore}{\kern0pt}derives{\isachardot}{\kern0pt}entails}\ {\isacharparenleft}{\kern0pt}\isaconst{sri{\isacharunderscore}{\kern0pt}host{\isachardot}{\kern0pt}sri{\isacharunderscore}{\kern0pt}derives}\ {\isacharbraceleft}{\kern0pt}{\isadigit{1}}{\isadigit{0}}{\isacharcomma}{\kern0pt}\ {\isadigit{1}}{\isadigit{1}}{\isacharbraceright}{\kern0pt}\ \isaconst{sgb{\isacharunderscore}{\kern0pt}ar}\ \isaconst{sgb{\isacharunderscore}{\kern0pt}ante}\ {\isacharparenleft}{\kern0pt}\isaconst{sri{\isacharunderscore}{\kern0pt}tab{\isachardot}{\kern0pt}sgf{\isacharunderscore}{\kern0pt}gfix}\ {\isacharbraceleft}{\kern0pt}{\isadigit{1}}{\isadigit{0}}{\isacharcomma}{\kern0pt}\ {\isadigit{1}}{\isadigit{1}}{\isacharbraceright}{\kern0pt}\ \isaconst{sgb{\isacharunderscore}{\kern0pt}ar}{\isacharparenright}{\kern0pt}\ {\isacharparenleft}{\kern0pt}{\isasymlambda}{\isacharunderscore}{\kern0pt}\ {\isacharunderscore}{\kern0pt}{\isachardot}{\kern0pt}\ {\isacharbrackleft}{\kern0pt}{\isacharbrackright}{\kern0pt}{\isacharparenright}{\kern0pt}{\isacharparenright}{\kern0pt}\ {\isasymemptyset}\ {\isacharparenleft}{\kern0pt}\isaconst{trmWF}\ \isaconst{trmNatD}\ \isaconst{bOpC}{\isacharparenright}{\kern0pt}}%
}%
\SNIP{SIGA-Paper-Statements:thm:sgs-separation-bh-0}{%
\isakeywordONE{thm}\isamarkupfalse%
\ sgs{\isacharunderscore}{\kern0pt}separation{\isacharunderscore}{\kern0pt}bh%
\isanewline%
}%
\SNIP{SIGA-Paper-Statements:thm:sgs-separation-bh-1}{%
\isa{\isaconst{prf{\isacharunderscore}{\kern0pt}derives{\isachardot}{\kern0pt}entails}\ {\isacharparenleft}{\kern0pt}\isaconst{sri{\isacharunderscore}{\kern0pt}host{\isachardot}{\kern0pt}sri{\isacharunderscore}{\kern0pt}derives}\ {\isacharbraceleft}{\kern0pt}{\isadigit{1}}{\isadigit{0}}{\isacharcomma}{\kern0pt}\ {\isadigit{1}}{\isadigit{1}}{\isacharbraceright}{\kern0pt}\ \isaconst{sgb{\isacharunderscore}{\kern0pt}ar}\ \isaconst{sgb{\isacharunderscore}{\kern0pt}ante}\ {\isacharparenleft}{\kern0pt}\isaconst{sri{\isacharunderscore}{\kern0pt}tab{\isachardot}{\kern0pt}sgf{\isacharunderscore}{\kern0pt}gfix}\ {\isacharbraceleft}{\kern0pt}{\isadigit{1}}{\isadigit{0}}{\isacharcomma}{\kern0pt}\ {\isadigit{1}}{\isadigit{1}}{\isacharbraceright}{\kern0pt}\ \isaconst{sgb{\isacharunderscore}{\kern0pt}ar}{\isacharparenright}{\kern0pt}\ {\isacharparenleft}{\kern0pt}{\isasymlambda}{\isacharunderscore}{\kern0pt}\ {\isacharunderscore}{\kern0pt}{\isachardot}{\kern0pt}\ {\isacharbrackleft}{\kern0pt}{\isacharbrackright}{\kern0pt}{\isacharparenright}{\kern0pt}{\isacharparenright}{\kern0pt}\ {\isasymemptyset}\ {\isacharparenleft}{\kern0pt}\isaconst{trmWF}\ \isaconst{trmNatD}\ \isaconst{bOpC}{\isacharparenright}{\kern0pt}\ {\isasymand}\ {\isasymnot}\ \isaconst{prf{\isacharunderscore}{\kern0pt}derives{\isachardot}{\kern0pt}entails}\ \isaconst{gi{\isachardot}{\kern0pt}derives}\ {\isasymemptyset}\ {\isacharparenleft}{\kern0pt}\isaconst{trmWF}\ \isaconst{trmNatD}\ \isaconst{bOpC}{\isacharparenright}{\kern0pt}\ {\isasymand}\ {\isacharparenleft}{\kern0pt}{\isasymforall}\isabound{{\isasymGamma}}\ \isabound{c}{\isachardot}{\kern0pt}\ \isaconst{prf{\isacharunderscore}{\kern0pt}derives{\isachardot}{\kern0pt}entails}\ \isaconst{gi{\isachardot}{\kern0pt}derives}\ \isabound{{\isasymGamma}}\ \isabound{c}\ {\isasymlongrightarrow}\ \isaconst{prf{\isacharunderscore}{\kern0pt}derives{\isachardot}{\kern0pt}entails}\ {\isacharparenleft}{\kern0pt}\isaconst{sri{\isacharunderscore}{\kern0pt}host{\isachardot}{\kern0pt}sri{\isacharunderscore}{\kern0pt}derives}\ {\isacharbraceleft}{\kern0pt}{\isadigit{1}}{\isadigit{0}}{\isacharcomma}{\kern0pt}\ {\isadigit{1}}{\isadigit{1}}{\isacharbraceright}{\kern0pt}\ \isaconst{sgb{\isacharunderscore}{\kern0pt}ar}\ \isaconst{sgb{\isacharunderscore}{\kern0pt}ante}\ {\isacharparenleft}{\kern0pt}\isaconst{sri{\isacharunderscore}{\kern0pt}tab{\isachardot}{\kern0pt}sgf{\isacharunderscore}{\kern0pt}gfix}\ {\isacharbraceleft}{\kern0pt}{\isadigit{1}}{\isadigit{0}}{\isacharcomma}{\kern0pt}\ {\isadigit{1}}{\isadigit{1}}{\isacharbraceright}{\kern0pt}\ \isaconst{sgb{\isacharunderscore}{\kern0pt}ar}{\isacharparenright}{\kern0pt}\ {\isacharparenleft}{\kern0pt}{\isasymlambda}{\isacharunderscore}{\kern0pt}\ {\isacharunderscore}{\kern0pt}{\isachardot}{\kern0pt}\ {\isacharbrackleft}{\kern0pt}{\isacharbrackright}{\kern0pt}{\isacharparenright}{\kern0pt}{\isacharparenright}{\kern0pt}\ \isabound{{\isasymGamma}}\ \isabound{c}{\isacharparenright}{\kern0pt}}%
}%
\SNIP{SIGA-Paper-Statements:context:gi+1-0}{%
\isakeywordONE{context}\isamarkupfalse%
\ gi%
}%
\SNIP{SIGA-Paper-Statements:thm:sgs-not-WF-bOpC-0}{%
\isakeywordONE{thm}\isamarkupfalse%
\ sgs{\isacharunderscore}{\kern0pt}not{\isacharunderscore}{\kern0pt}WF{\isacharunderscore}{\kern0pt}bOpC%
\isanewline%
}%
\SNIP{SIGA-Paper-Statements:thm:sgs-not-WF-bOpC-1}{%
\isa{{\isasymnot}\ {\isasymemptyset}\ {\isasymturnstile}\ \isaconst{rga{\isachardot}{\kern0pt}trmWF}\ \isaconst{rga{\isachardot}{\kern0pt}trmNatD}\ \isaconst{rga{\isachardot}{\kern0pt}bOpC}}%
}%
\SNIP{SIGA-Paper-Statements:context:rga+12-0}{%
\isakeywordONE{context}\isamarkupfalse%
\ rga%
}%
\SNIP{SIGA-Paper-Statements:thm:sgo-M-0}{%
\isakeywordONE{thm}\isamarkupfalse%
\ sgo{\isacharunderscore}{\kern0pt}M{\isachardot}{\kern0pt}simps%
\isanewline%
}%
\SNIP{SIGA-Paper-Statements:thm:sgo-M-1}{%
\isa{\isaconst{sgo{\isacharunderscore}{\kern0pt}M}\ \isavar{kR}\ \isavar{k}\ {\isadigit{0}}\ {\isacharequal}{\kern0pt}\ {\isacharparenleft}{\kern0pt}{\isasymlambda}\isabound{y}{\isachardot}{\kern0pt}\ \isaconst{trmAcc}\ {\isacharparenleft}{\kern0pt}\isaconst{oOpCK}\ \isavar{k}{\isacharparenright}{\kern0pt}\ \isactrlbold {\isasymcdot}\ {\isacharparenleft}{\kern0pt}\isaconst{cmp}\ \isaconst{oHdIdx}\ \isactrlbold {\isasymcdot}\ \isactrlbold {\isadigit{0}}\ \isactrlbold {\isasymcdot}\ {\isacharparenleft}{\kern0pt}\isaconst{cmp}\ \isaconst{oKmIdx}\ \isactrlbold {\isasymcdot}\ \isactrlbold {\isadigit{0}}\ \isactrlbold {\isasymcdot}\ \isabound{y}{\isacharparenright}{\kern0pt}{\isacharparenright}{\kern0pt}{\isacharparenright}{\kern0pt}\isasep\isanewline
}%
\SNIP{SIGA-Paper-Statements:thm:sgo-M-2}{%
\isaconst{sgo{\isacharunderscore}{\kern0pt}M}\ \isavar{kR}\ \isavar{k}\ {\isacharparenleft}{\kern0pt}\isaconst{Suc}\ \isavar{i}{\isacharparenright}{\kern0pt}\ {\isacharequal}{\kern0pt}\ {\isacharparenleft}{\kern0pt}{\isasymlambda}\isabound{y}{\isachardot}{\kern0pt}\ \isaconst{sgo{\isacharunderscore}{\kern0pt}M}\ \isavar{kR}\ \isavar{k}\ \isavar{i}\ \isabound{y}\ \isactrlbold {\isasymand}\ \isaconst{sgo{\isacharunderscore}{\kern0pt}accW}\ {\isacharparenleft}{\kern0pt}\isavar{kR}\ \isavar{i}{\isacharparenright}{\kern0pt}\ \isactrlbold {\isasymcdot}\ {\isacharparenleft}{\kern0pt}\isaconst{cmp}\ \isaconst{oHdIdx}\ \isactrlbold {\isasymcdot}\ \isactrlbold {\isadigit{0}}\ \isactrlbold {\isasymcdot}\ {\isacharparenleft}{\kern0pt}\isaconst{cmp}\ \isaconst{oKmIdx}\ \isactrlbold {\isasymcdot}\ {\isacharparenleft}{\kern0pt}\isactrlbold n\isaconst{Suc}\ \isavar{i}{\isacharparenright}{\kern0pt}\ \isactrlbold {\isasymcdot}\ \isabound{y}{\isacharparenright}{\kern0pt}{\isacharparenright}{\kern0pt}{\isacharparenright}{\kern0pt}}%
}%
\SNIP{SIGA-Paper-Statements:thm:sgo-ex-def-0}{%
\isakeywordONE{thm}\isamarkupfalse%
\ sgo{\isacharunderscore}{\kern0pt}ex{\isacharunderscore}{\kern0pt}def%
\isanewline%
}%
\SNIP{SIGA-Paper-Statements:thm:sgo-ex-def-1}{%
\isa{\isaconst{sgo{\isacharunderscore}{\kern0pt}ex}\ \isavar{slt}\ \isavar{sR}\ \isavar{E}\ \isavar{ar}\ \isavar{lv}\ \isavar{ante}\ \isavar{k}\ \isavar{kR}\ \isavar{kM}\ {\isasymequiv}\ \isaconst{sgf{\isacharunderscore}{\kern0pt}host{\isadigit{0}}}\ \isavar{slt}\ \isavar{sR}\ \isavar{E}\ \isavar{ar}\ \isavar{lv}\ \isavar{ante}\ {\isasymand}\ \isaconst{sgo{\isacharunderscore}{\kern0pt}ex{\isacharunderscore}{\kern0pt}axioms}\ \isavar{E}\ \isavar{ar}\ \isavar{ante}\ \isavar{k}\ \isavar{kR}\ \isavar{kM}}%
}%
\SNIP{SIGA-Paper-Statements:thm:sgo-ex-axioms-def-0}{%
\isakeywordONE{thm}\isamarkupfalse%
\ sgo{\isacharunderscore}{\kern0pt}ex{\isacharunderscore}{\kern0pt}axioms{\isacharunderscore}{\kern0pt}def%
\isanewline%
}%
\SNIP{SIGA-Paper-Statements:thm:sgo-ex-axioms-def-1}{%
\isa{\isaconst{sgo{\isacharunderscore}{\kern0pt}ex{\isacharunderscore}{\kern0pt}axioms}\ \isavar{E}\ \isavar{ar}\ \isavar{ante}\ \isavar{k}\ \isavar{kR}\ \isavar{kM}\ {\isasymequiv}\ {\isacharparenleft}{\kern0pt}{\isadigit{0}}\ {\isacharless}{\kern0pt}\ \isavar{k}\ {\isasymand}\ {\isacharparenleft}{\kern0pt}{\isasymforall}\isabound{i}{\isacharless}{\kern0pt}\isavar{k}{\isachardot}{\kern0pt}\ \isavar{kR}\ \isabound{i}\ {\isasymin}\ \isavar{E}{\isacharparenright}{\kern0pt}\ {\isasymand}\ {\isacharparenleft}{\kern0pt}{\isasymforall}\isabound{i}{\isacharless}{\kern0pt}\isavar{k}{\isachardot}{\kern0pt}\ \isavar{ar}\ {\isacharparenleft}{\kern0pt}\isavar{kR}\ \isabound{i}{\isacharparenright}{\kern0pt}\ {\isacharequal}{\kern0pt}\ {\isadigit{2}}{\isacharparenright}{\kern0pt}{\isacharparenright}{\kern0pt}\ {\isasymand}\ {\isacharparenleft}{\kern0pt}{\isacharparenleft}{\kern0pt}{\isasymforall}\isabound{i}\ \isabound{x}\ \isabound{j}{\isachardot}{\kern0pt}\ \isabound{i}\ {\isacharless}{\kern0pt}\ \isavar{k}\ {\isasymlongrightarrow}\ \isavar{ante}\ {\isacharparenleft}{\kern0pt}\isavar{kR}\ \isabound{i}{\isacharparenright}{\kern0pt}\ {\isacharbrackleft}{\kern0pt}\isabound{x}{\isacharcomma}{\kern0pt}\ \isabound{j}{\isacharbrackright}{\kern0pt}\ {\isacharequal}{\kern0pt}\ \isaconst{gigc{\isachardot}{\kern0pt}trmAnd}\ {\isacharparenleft}{\kern0pt}\isaconst{rga{\isachardot}{\kern0pt}sgo{\isacharunderscore}{\kern0pt}M}\ \isavar{kR}\ \isavar{k}\ \isabound{i}\ \isabound{j}{\isacharparenright}{\kern0pt}\ {\isacharparenleft}{\kern0pt}\isaconst{gigc{\isachardot}{\kern0pt}trmApp}\ {\isacharparenleft}{\kern0pt}\isaconst{gigc{\isachardot}{\kern0pt}trmApp}\ {\isacharparenleft}{\kern0pt}\isaconst{rga{\isachardot}{\kern0pt}oOpK}\ \isavar{k}{\isacharparenright}{\kern0pt}\ \isabound{j}{\isacharparenright}{\kern0pt}\ \isabound{x}{\isacharparenright}{\kern0pt}{\isacharparenright}{\kern0pt}\ {\isasymand}\ {\isacharparenleft}{\kern0pt}{\isasymforall}\isabound{i}{\isacharless}{\kern0pt}\isavar{k}{\isachardot}{\kern0pt}\ \isavar{kM}\ \isabound{i}\ {\isasymin}\ \isavar{E}{\isacharparenright}{\kern0pt}{\isacharparenright}{\kern0pt}\ {\isasymand}\ {\isacharparenleft}{\kern0pt}{\isasymforall}\isabound{i}{\isacharless}{\kern0pt}\isavar{k}{\isachardot}{\kern0pt}\ \isavar{ar}\ {\isacharparenleft}{\kern0pt}\isavar{kM}\ \isabound{i}{\isacharparenright}{\kern0pt}\ {\isacharequal}{\kern0pt}\ {\isadigit{1}}{\isacharparenright}{\kern0pt}\ {\isasymand}\ {\isacharparenleft}{\kern0pt}{\isasymforall}\isabound{i}\ \isabound{y}{\isachardot}{\kern0pt}\ \isabound{i}\ {\isacharless}{\kern0pt}\ \isavar{k}\ {\isasymlongrightarrow}\ \isavar{ante}\ {\isacharparenleft}{\kern0pt}\isavar{kM}\ \isabound{i}{\isacharparenright}{\kern0pt}\ {\isacharbrackleft}{\kern0pt}\isabound{y}{\isacharbrackright}{\kern0pt}\ {\isacharequal}{\kern0pt}\ \isaconst{rga{\isachardot}{\kern0pt}sgo{\isacharunderscore}{\kern0pt}M}\ \isavar{kR}\ \isavar{k}\ \isabound{i}\ \isabound{y}{\isacharparenright}{\kern0pt}}%
}%
\SNIP{SIGA-Paper-Statements:context:sgo-ex-0}{%
\isakeywordONE{context}\isamarkupfalse%
\ sgo{\isacharunderscore}{\kern0pt}ex%
}%
\SNIP{SIGA-Paper-Statements:thm:sgo-WF-otk-0}{%
\isakeywordONE{thm}\isamarkupfalse%
\ sgo{\isacharunderscore}{\kern0pt}WF{\isacharunderscore}{\kern0pt}otk%
\isanewline%
}%
\SNIP{SIGA-Paper-Statements:thm:sgo-WF-otk-1}{%
\isa{{\isasymemptyset}\ {\isasymturnstile}\ \isaconst{trmWF}\ \isaconst{trmNatD}\ {\isacharparenleft}{\kern0pt}\isaconst{oOpCK}\ \isafree{k}{\isacharparenright}{\kern0pt}}%
}%
\SNIP{SIGA-Paper-Statements:context:rga+13-0}{%
\isakeywordONE{context}\isamarkupfalse%
\ rga%
}%
\SNIP{SIGA-Paper-Statements:thm:rku-E-def-0}{%
\isakeywordONE{thm}\isamarkupfalse%
\ rku{\isacharunderscore}{\kern0pt}E{\isacharunderscore}{\kern0pt}def%
\isanewline%
}%
\SNIP{SIGA-Paper-Statements:thm:rku-E-def-1}{%
\isa{\isaconst{rku{\isacharunderscore}{\kern0pt}E}\ {\isasymequiv}\ {\isacharbraceleft}{\kern0pt}\isabound{k}{\isachardot}{\kern0pt}\ {\isadigit{1}}{\isadigit{0}}{\isadigit{0}}{\isadigit{0}}\ {\isasymle}\ \isabound{k}{\isacharbraceright}{\kern0pt}}%
}%
\SNIP{SIGA-Paper-Statements:thm:rku-T-def-0}{%
\isakeywordONE{thm}\isamarkupfalse%
\ rku{\isacharunderscore}{\kern0pt}T{\isacharunderscore}{\kern0pt}def%
\isanewline%
}%
\SNIP{SIGA-Paper-Statements:thm:rku-T-def-1}{%
\isa{\isaconst{rku{\isacharunderscore}{\kern0pt}T}\ \isavar{k}\ {\isasymequiv}\ \isaconst{decode}\ {\isacharparenleft}{\kern0pt}\isaconst{cpx}\ {\isacharparenleft}{\kern0pt}\isavar{k}\ {\isacharminus}{\kern0pt}\ {\isadigit{1}}{\isadigit{0}}{\isadigit{0}}{\isadigit{0}}{\isacharparenright}{\kern0pt}{\isacharparenright}{\kern0pt}}%
}%
\SNIP{SIGA-Paper-Statements:thm:rku-ar-def-0}{%
\isakeywordONE{thm}\isamarkupfalse%
\ rku{\isacharunderscore}{\kern0pt}ar{\isacharunderscore}{\kern0pt}def%
\isanewline%
}%
\SNIP{SIGA-Paper-Statements:thm:rku-ar-def-1}{%
\isa{\isaconst{rku{\isacharunderscore}{\kern0pt}ar}\ \isavar{k}\ {\isasymequiv}\ \isaconst{cpx}\ {\isacharparenleft}{\kern0pt}\isaconst{cpy}\ {\isacharparenleft}{\kern0pt}\isavar{k}\ {\isacharminus}{\kern0pt}\ {\isadigit{1}}{\isadigit{0}}{\isadigit{0}}{\isadigit{0}}{\isacharparenright}{\kern0pt}{\isacharparenright}{\kern0pt}}%
}%
\SNIP{SIGA-Paper-Statements:thm:rku-lv-def-0}{%
\isakeywordONE{thm}\isamarkupfalse%
\ rku{\isacharunderscore}{\kern0pt}lv{\isacharunderscore}{\kern0pt}def%
\isanewline%
}%
\SNIP{SIGA-Paper-Statements:thm:rku-lv-def-1}{%
\isa{\isaconst{rku{\isacharunderscore}{\kern0pt}lv}\ \isavar{k}\ {\isasymequiv}\ \isaconst{cpx}\ {\isacharparenleft}{\kern0pt}\isaconst{cpy}\ {\isacharparenleft}{\kern0pt}\isaconst{cpy}\ {\isacharparenleft}{\kern0pt}\isavar{k}\ {\isacharminus}{\kern0pt}\ {\isadigit{1}}{\isadigit{0}}{\isadigit{0}}{\isadigit{0}}{\isacharparenright}{\kern0pt}{\isacharparenright}{\kern0pt}{\isacharparenright}{\kern0pt}}%
}%
\SNIP{SIGA-Paper-Statements:thm:rku-ante-def-0}{%
\isakeywordONE{thm}\isamarkupfalse%
\ rku{\isacharunderscore}{\kern0pt}ante{\isacharunderscore}{\kern0pt}def%
\isanewline%
}%
\SNIP{SIGA-Paper-Statements:thm:rku-ante-def-1}{%
\isa{\isaconst{rku{\isacharunderscore}{\kern0pt}ante}\ \isavar{k}\ \isavar{ts}\ {\isasymequiv}\ if\ \isaconst{rku{\isacharunderscore}{\kern0pt}good}\ \isavar{k}\ {\isasymand}\ \isaconst{length}\ \isavar{ts}\ {\isacharequal}{\kern0pt}\ \isaconst{rku{\isacharunderscore}{\kern0pt}ar}\ \isavar{k}\ then\ \isaconst{trm{\isacharunderscore}{\kern0pt}subl}\ \isavar{ts}\ {\isacharparenleft}{\kern0pt}\isaconst{rku{\isacharunderscore}{\kern0pt}T}\ \isavar{k}{\isacharparenright}{\kern0pt}\ else\ \isactrlbold {\isadigit{0}}\ \isactrlbold {\isacharequal}{\kern0pt}\ \isactrlbold S\ \isactrlbold {\isadigit{0}}}%
}%
\SNIP{SIGA-Paper-Statements:thm:sgu-WF-otk-0}{%
\isakeywordONE{thm}\isamarkupfalse%
\ sgu{\isacharunderscore}{\kern0pt}WF{\isacharunderscore}{\kern0pt}otk%
\isanewline%
}%
\SNIP{SIGA-Paper-Statements:thm:sgu-WF-otk-1}{%
\isa{{\isadigit{0}}\ {\isacharless}{\kern0pt}\ \isavar{k}\ {\isasymLongrightarrow}\ \isaconst{prf{\isacharunderscore}{\kern0pt}derives{\isachardot}{\kern0pt}entails}\ {\isacharparenleft}{\kern0pt}\isaconst{sri{\isacharunderscore}{\kern0pt}host{\isachardot}{\kern0pt}sri{\isacharunderscore}{\kern0pt}derives}\ \isaconst{rku{\isacharunderscore}{\kern0pt}E}\ \isaconst{rku{\isacharunderscore}{\kern0pt}ar}\ \isaconst{rku{\isacharunderscore}{\kern0pt}ante}\ {\isacharparenleft}{\kern0pt}\isaconst{sri{\isacharunderscore}{\kern0pt}tab{\isachardot}{\kern0pt}sgf{\isacharunderscore}{\kern0pt}gfix}\ \isaconst{rku{\isacharunderscore}{\kern0pt}E}\ \isaconst{rku{\isacharunderscore}{\kern0pt}ar}{\isacharparenright}{\kern0pt}\ {\isacharparenleft}{\kern0pt}{\isasymlambda}{\isacharunderscore}{\kern0pt}\ {\isacharunderscore}{\kern0pt}{\isachardot}{\kern0pt}\ {\isacharbrackleft}{\kern0pt}{\isacharbrackright}{\kern0pt}{\isacharparenright}{\kern0pt}{\isacharparenright}{\kern0pt}\ {\isasymemptyset}\ {\isacharparenleft}{\kern0pt}\isaconst{trmWF}\ \isaconst{trmNatD}\ {\isacharparenleft}{\kern0pt}\isaconst{oOpCK}\ \isavar{k}{\isacharparenright}{\kern0pt}{\isacharparenright}{\kern0pt}}%
}%
\SNIP{SIGA-Paper-Statements:thm:sgs-separation-otk-0}{%
\isakeywordONE{thm}\isamarkupfalse%
\ sgs{\isacharunderscore}{\kern0pt}separation{\isacharunderscore}{\kern0pt}otk%
\isanewline%
}%
\SNIP{SIGA-Paper-Statements:thm:sgs-separation-otk-1}{%
\isa{{\isadigit{0}}\ {\isacharless}{\kern0pt}\ \isavar{k}\ {\isasymLongrightarrow}\ \isaconst{prf{\isacharunderscore}{\kern0pt}derives{\isachardot}{\kern0pt}entails}\ {\isacharparenleft}{\kern0pt}\isaconst{sri{\isacharunderscore}{\kern0pt}host{\isachardot}{\kern0pt}sri{\isacharunderscore}{\kern0pt}derives}\ \isaconst{rku{\isacharunderscore}{\kern0pt}E}\ \isaconst{rku{\isacharunderscore}{\kern0pt}ar}\ \isaconst{rku{\isacharunderscore}{\kern0pt}ante}\ {\isacharparenleft}{\kern0pt}\isaconst{sri{\isacharunderscore}{\kern0pt}tab{\isachardot}{\kern0pt}sgf{\isacharunderscore}{\kern0pt}gfix}\ \isaconst{rku{\isacharunderscore}{\kern0pt}E}\ \isaconst{rku{\isacharunderscore}{\kern0pt}ar}{\isacharparenright}{\kern0pt}\ {\isacharparenleft}{\kern0pt}{\isasymlambda}{\isacharunderscore}{\kern0pt}\ {\isacharunderscore}{\kern0pt}{\isachardot}{\kern0pt}\ {\isacharbrackleft}{\kern0pt}{\isacharbrackright}{\kern0pt}{\isacharparenright}{\kern0pt}{\isacharparenright}{\kern0pt}\ {\isasymemptyset}\ {\isacharparenleft}{\kern0pt}\isaconst{trmWF}\ \isaconst{trmNatD}\ {\isacharparenleft}{\kern0pt}\isaconst{oOpCK}\ \isavar{k}{\isacharparenright}{\kern0pt}{\isacharparenright}{\kern0pt}\ {\isasymand}\ {\isasymnot}\ \isaconst{prf{\isacharunderscore}{\kern0pt}derives{\isachardot}{\kern0pt}entails}\ \isaconst{gi{\isachardot}{\kern0pt}derives}\ {\isasymemptyset}\ {\isacharparenleft}{\kern0pt}\isaconst{trmWF}\ \isaconst{trmNatD}\ {\isacharparenleft}{\kern0pt}\isaconst{oOpCK}\ \isavar{k}{\isacharparenright}{\kern0pt}{\isacharparenright}{\kern0pt}\ {\isasymand}\ {\isacharparenleft}{\kern0pt}{\isasymforall}\isabound{{\isasymGamma}}\ \isabound{c}{\isachardot}{\kern0pt}\ \isaconst{prf{\isacharunderscore}{\kern0pt}derives{\isachardot}{\kern0pt}entails}\ \isaconst{gi{\isachardot}{\kern0pt}derives}\ \isabound{{\isasymGamma}}\ \isabound{c}\ {\isasymlongrightarrow}\ \isaconst{prf{\isacharunderscore}{\kern0pt}derives{\isachardot}{\kern0pt}entails}\ {\isacharparenleft}{\kern0pt}\isaconst{sri{\isacharunderscore}{\kern0pt}host{\isachardot}{\kern0pt}sri{\isacharunderscore}{\kern0pt}derives}\ \isaconst{rku{\isacharunderscore}{\kern0pt}E}\ \isaconst{rku{\isacharunderscore}{\kern0pt}ar}\ \isaconst{rku{\isacharunderscore}{\kern0pt}ante}\ {\isacharparenleft}{\kern0pt}\isaconst{sri{\isacharunderscore}{\kern0pt}tab{\isachardot}{\kern0pt}sgf{\isacharunderscore}{\kern0pt}gfix}\ \isaconst{rku{\isacharunderscore}{\kern0pt}E}\ \isaconst{rku{\isacharunderscore}{\kern0pt}ar}{\isacharparenright}{\kern0pt}\ {\isacharparenleft}{\kern0pt}{\isasymlambda}{\isacharunderscore}{\kern0pt}\ {\isacharunderscore}{\kern0pt}{\isachardot}{\kern0pt}\ {\isacharbrackleft}{\kern0pt}{\isacharbrackright}{\kern0pt}{\isacharparenright}{\kern0pt}{\isacharparenright}{\kern0pt}\ \isabound{{\isasymGamma}}\ \isabound{c}{\isacharparenright}{\kern0pt}}%
}%
\SNIP{SIGA-Paper-Statements:context:gi+2-0}{%
\isakeywordONE{context}\isamarkupfalse%
\ gi%
}%
\SNIP{SIGA-Paper-Statements:thm:sgs-not-WF-oOpCK-0}{%
\isakeywordONE{thm}\isamarkupfalse%
\ sgs{\isacharunderscore}{\kern0pt}not{\isacharunderscore}{\kern0pt}WF{\isacharunderscore}{\kern0pt}oOpCK%
\isanewline%
}%
\SNIP{SIGA-Paper-Statements:thm:sgs-not-WF-oOpCK-1}{%
\isa{{\isadigit{0}}\ {\isacharless}{\kern0pt}\ \isavar{k}\ {\isasymLongrightarrow}\ {\isasymnot}\ {\isasymemptyset}\ {\isasymturnstile}\ \isaconst{rga{\isachardot}{\kern0pt}trmWF}\ \isaconst{rga{\isachardot}{\kern0pt}trmNatD}\ {\isacharparenleft}{\kern0pt}\isaconst{rga{\isachardot}{\kern0pt}oOpCK}\ \isavar{k}{\isacharparenright}{\kern0pt}}%
}%
\SNIP{SIGA-Paper-Statements:context:rga+14-0}{%
\isakeywordONE{context}\isamarkupfalse%
\ rga%
}%
\SNIP{SIGA-Paper-Statements:thm:sgl-ante0-def-0}{%
\isakeywordONE{thm}\isamarkupfalse%
\ sgl{\isacharunderscore}{\kern0pt}ante{\isadigit{0}}{\isacharunderscore}{\kern0pt}def%
\isanewline%
}%
\SNIP{SIGA-Paper-Statements:thm:sgl-ante0-def-1}{%
\isa{\isaconst{sgl{\isacharunderscore}{\kern0pt}ante{\isadigit{0}}}\ \isavar{k}\ \isavar{ts}\ {\isacharequal}{\kern0pt}\ \isaconst{sgl{\isacharunderscore}{\kern0pt}sl}\ \isavar{ts}\ {\isasymdownharpoonleft}\ {\isacharparenleft}{\kern0pt}if\ \isavar{k}\ {\isacharequal}{\kern0pt}\ {\isadigit{1}}{\isadigit{0}}\ then\ \isaconst{sgl{\isacharunderscore}{\kern0pt}T{\isadigit{1}}{\isadigit{0}}}\ else\ if\ \isavar{k}\ {\isacharequal}{\kern0pt}\ {\isadigit{1}}{\isadigit{1}}\ then\ \isaconst{sgl{\isacharunderscore}{\kern0pt}T{\isadigit{1}}{\isadigit{1}}}\ else\ if\ \isavar{k}\ {\isacharequal}{\kern0pt}\ {\isadigit{1}}{\isadigit{2}}\ then\ \isaconst{sgl{\isacharunderscore}{\kern0pt}T{\isadigit{1}}{\isadigit{2}}}\ else\ \isaconst{sgl{\isacharunderscore}{\kern0pt}T{\isadigit{1}}{\isadigit{3}}}{\isacharparenright}{\kern0pt}}%
}%
\SNIP{SIGA-Paper-Statements:thm:sgl-ar0-def-0}{%
\isakeywordONE{thm}\isamarkupfalse%
\ sgl{\isacharunderscore}{\kern0pt}ar{\isadigit{0}}{\isacharunderscore}{\kern0pt}def%
\isanewline%
}%
\SNIP{SIGA-Paper-Statements:thm:sgl-ar0-def-1}{%
\isa{\isaconst{sgl{\isacharunderscore}{\kern0pt}ar{\isadigit{0}}}\ \isavar{k}\ {\isacharequal}{\kern0pt}\ {\isacharparenleft}{\kern0pt}if\ \isavar{k}\ {\isacharequal}{\kern0pt}\ {\isadigit{1}}{\isadigit{1}}\ {\isasymor}\ \isavar{k}\ {\isacharequal}{\kern0pt}\ {\isadigit{1}}{\isadigit{3}}\ then\ {\isadigit{2}}\ else\ {\isadigit{3}}{\isacharparenright}{\kern0pt}}%
}%
\SNIP{SIGA-Paper-Statements:thm:sgl-rk0-def-0}{%
\isakeywordONE{thm}\isamarkupfalse%
\ sgl{\isacharunderscore}{\kern0pt}rk{\isadigit{0}}{\isacharunderscore}{\kern0pt}def%
\isanewline%
}%
\SNIP{SIGA-Paper-Statements:thm:sgl-rk0-def-1}{%
\isa{\isaconst{sgl{\isacharunderscore}{\kern0pt}rk{\isadigit{0}}}\ \isavar{k}\ {\isacharequal}{\kern0pt}\ {\isacharparenleft}{\kern0pt}if\ \isavar{k}\ {\isacharequal}{\kern0pt}\ {\isadigit{1}}{\isadigit{0}}\ then\ {\isadigit{0}}\ else\ {\isadigit{1}}{\isacharparenright}{\kern0pt}}%
}%
\SNIP{SIGA-Paper-Statements:thm:sgl-tab-0}{%
\isakeywordONE{thm}\isamarkupfalse%
\ sgl{\isacharunderscore}{\kern0pt}tab%
\isanewline%
}%
\SNIP{SIGA-Paper-Statements:thm:sgl-tab-1}{%
\isa{\isaconst{sri{\isacharunderscore}{\kern0pt}tab}\ \isaconst{sri{\isacharunderscore}{\kern0pt}nlt}\ \isaconst{sri{\isacharunderscore}{\kern0pt}nR}\ {\isacharbraceleft}{\kern0pt}{\isadigit{1}}{\isadigit{0}}{\isacharcomma}{\kern0pt}\ {\isadigit{1}}{\isadigit{1}}{\isacharcomma}{\kern0pt}\ {\isadigit{1}}{\isadigit{2}}{\isacharcomma}{\kern0pt}\ {\isadigit{1}}{\isadigit{3}}{\isacharbraceright}{\kern0pt}\ \isaconst{sgl{\isacharunderscore}{\kern0pt}ar{\isadigit{0}}}\ \isaconst{sgl{\isacharunderscore}{\kern0pt}rk{\isadigit{0}}}\ \isaconst{sgl{\isacharunderscore}{\kern0pt}ante{\isadigit{0}}}}%
}%
\SNIP{SIGA-Paper-Statements:thm:sgl-not-old-0}{%
\isakeywordONE{thm}\isamarkupfalse%
\ sgl{\isacharunderscore}{\kern0pt}not{\isacharunderscore}{\kern0pt}old%
\isanewline%
}%
\SNIP{SIGA-Paper-Statements:thm:sgl-not-old-1}{%
\isa{{\isasymnot}\ \isaconst{sri{\isacharunderscore}{\kern0pt}tab{\isacharunderscore}{\kern0pt}lv}\ \isaconst{sri{\isacharunderscore}{\kern0pt}nlt}\ \isaconst{sri{\isacharunderscore}{\kern0pt}nR}\ {\isacharbraceleft}{\kern0pt}{\isadigit{1}}{\isadigit{0}}{\isacharcomma}{\kern0pt}\ {\isadigit{1}}{\isadigit{1}}{\isacharcomma}{\kern0pt}\ {\isadigit{1}}{\isadigit{2}}{\isacharcomma}{\kern0pt}\ {\isadigit{1}}{\isadigit{3}}{\isacharbraceright}{\kern0pt}\ \isaconst{sgl{\isacharunderscore}{\kern0pt}ar{\isadigit{0}}}\ \isavar{lv}\ \isaconst{sgl{\isacharunderscore}{\kern0pt}ante{\isadigit{0}}}}%
}%
\SNIP{SIGA-Paper-Statements:thm:sgl-WF-omega-tab-0}{%
\isakeywordONE{thm}\isamarkupfalse%
\ sgl{\isacharunderscore}{\kern0pt}WF{\isacharunderscore}{\kern0pt}omega{\isacharunderscore}{\kern0pt}tab%
\isanewline%
}%
\SNIP{SIGA-Paper-Statements:thm:sgl-WF-omega-tab-1}{%
\isa{\isaconst{prf{\isacharunderscore}{\kern0pt}derives{\isachardot}{\kern0pt}entails}\ {\isacharparenleft}{\kern0pt}\isaconst{sri{\isacharunderscore}{\kern0pt}host{\isachardot}{\kern0pt}sri{\isacharunderscore}{\kern0pt}derives}\ {\isacharbraceleft}{\kern0pt}{\isadigit{1}}{\isadigit{0}}{\isacharcomma}{\kern0pt}\ {\isadigit{1}}{\isadigit{1}}{\isacharcomma}{\kern0pt}\ {\isadigit{1}}{\isadigit{2}}{\isacharcomma}{\kern0pt}\ {\isadigit{1}}{\isadigit{3}}{\isacharbraceright}{\kern0pt}\ \isaconst{sgl{\isacharunderscore}{\kern0pt}ar{\isadigit{0}}}\ \isaconst{sgl{\isacharunderscore}{\kern0pt}ante{\isadigit{0}}}\ {\isacharparenleft}{\kern0pt}\isaconst{sri{\isacharunderscore}{\kern0pt}tab{\isachardot}{\kern0pt}sgf{\isacharunderscore}{\kern0pt}gfix}\ {\isacharbraceleft}{\kern0pt}{\isadigit{1}}{\isadigit{0}}{\isacharcomma}{\kern0pt}\ {\isadigit{1}}{\isadigit{1}}{\isacharcomma}{\kern0pt}\ {\isadigit{1}}{\isadigit{2}}{\isacharcomma}{\kern0pt}\ {\isadigit{1}}{\isadigit{3}}{\isacharbraceright}{\kern0pt}\ \isaconst{sgl{\isacharunderscore}{\kern0pt}ar{\isadigit{0}}}{\isacharparenright}{\kern0pt}\ {\isacharparenleft}{\kern0pt}{\isasymlambda}{\isacharunderscore}{\kern0pt}\ {\isacharunderscore}{\kern0pt}{\isachardot}{\kern0pt}\ {\isacharbrackleft}{\kern0pt}{\isacharbrackright}{\kern0pt}{\isacharparenright}{\kern0pt}{\isacharparenright}{\kern0pt}\ {\isasymemptyset}\ {\isacharparenleft}{\kern0pt}\isaconst{trmWF}\ \isaconst{trmNatD}\ \isaconst{oOpC}{\isacharparenright}{\kern0pt}}%
}%
\SNIP{SIGA-Paper-Statements:thm:sgs-separation-omega-0}{%
\isakeywordONE{thm}\isamarkupfalse%
\ sgs{\isacharunderscore}{\kern0pt}separation{\isacharunderscore}{\kern0pt}omega%
\isanewline%
}%
\SNIP{SIGA-Paper-Statements:thm:sgs-separation-omega-1}{%
\isa{\isaconst{prf{\isacharunderscore}{\kern0pt}derives{\isachardot}{\kern0pt}entails}\ {\isacharparenleft}{\kern0pt}\isaconst{sri{\isacharunderscore}{\kern0pt}host{\isachardot}{\kern0pt}sri{\isacharunderscore}{\kern0pt}derives}\ {\isacharbraceleft}{\kern0pt}{\isadigit{1}}{\isadigit{0}}{\isacharcomma}{\kern0pt}\ {\isadigit{1}}{\isadigit{1}}{\isacharcomma}{\kern0pt}\ {\isadigit{1}}{\isadigit{2}}{\isacharcomma}{\kern0pt}\ {\isadigit{1}}{\isadigit{3}}{\isacharbraceright}{\kern0pt}\ \isaconst{sgl{\isacharunderscore}{\kern0pt}ar{\isadigit{0}}}\ \isaconst{sgl{\isacharunderscore}{\kern0pt}ante{\isadigit{0}}}\ {\isacharparenleft}{\kern0pt}\isaconst{sri{\isacharunderscore}{\kern0pt}tab{\isachardot}{\kern0pt}sgf{\isacharunderscore}{\kern0pt}gfix}\ {\isacharbraceleft}{\kern0pt}{\isadigit{1}}{\isadigit{0}}{\isacharcomma}{\kern0pt}\ {\isadigit{1}}{\isadigit{1}}{\isacharcomma}{\kern0pt}\ {\isadigit{1}}{\isadigit{2}}{\isacharcomma}{\kern0pt}\ {\isadigit{1}}{\isadigit{3}}{\isacharbraceright}{\kern0pt}\ \isaconst{sgl{\isacharunderscore}{\kern0pt}ar{\isadigit{0}}}{\isacharparenright}{\kern0pt}\ {\isacharparenleft}{\kern0pt}{\isasymlambda}{\isacharunderscore}{\kern0pt}\ {\isacharunderscore}{\kern0pt}{\isachardot}{\kern0pt}\ {\isacharbrackleft}{\kern0pt}{\isacharbrackright}{\kern0pt}{\isacharparenright}{\kern0pt}{\isacharparenright}{\kern0pt}\ {\isasymemptyset}\ {\isacharparenleft}{\kern0pt}\isaconst{trmWF}\ \isaconst{trmNatD}\ \isaconst{oOpC}{\isacharparenright}{\kern0pt}\ {\isasymand}\ {\isasymnot}\ \isaconst{prf{\isacharunderscore}{\kern0pt}derives{\isachardot}{\kern0pt}entails}\ \isaconst{gi{\isachardot}{\kern0pt}derives}\ {\isasymemptyset}\ {\isacharparenleft}{\kern0pt}\isaconst{trmWF}\ \isaconst{trmNatD}\ \isaconst{oOpC}{\isacharparenright}{\kern0pt}\ {\isasymand}\ {\isacharparenleft}{\kern0pt}{\isasymforall}\isabound{{\isasymGamma}}\ \isabound{c}{\isachardot}{\kern0pt}\ \isaconst{prf{\isacharunderscore}{\kern0pt}derives{\isachardot}{\kern0pt}entails}\ \isaconst{gi{\isachardot}{\kern0pt}derives}\ \isabound{{\isasymGamma}}\ \isabound{c}\ {\isasymlongrightarrow}\ \isaconst{prf{\isacharunderscore}{\kern0pt}derives{\isachardot}{\kern0pt}entails}\ {\isacharparenleft}{\kern0pt}\isaconst{sri{\isacharunderscore}{\kern0pt}host{\isachardot}{\kern0pt}sri{\isacharunderscore}{\kern0pt}derives}\ {\isacharbraceleft}{\kern0pt}{\isadigit{1}}{\isadigit{0}}{\isacharcomma}{\kern0pt}\ {\isadigit{1}}{\isadigit{1}}{\isacharcomma}{\kern0pt}\ {\isadigit{1}}{\isadigit{2}}{\isacharcomma}{\kern0pt}\ {\isadigit{1}}{\isadigit{3}}{\isacharbraceright}{\kern0pt}\ \isaconst{sgl{\isacharunderscore}{\kern0pt}ar{\isadigit{0}}}\ \isaconst{sgl{\isacharunderscore}{\kern0pt}ante{\isadigit{0}}}\ {\isacharparenleft}{\kern0pt}\isaconst{sri{\isacharunderscore}{\kern0pt}tab{\isachardot}{\kern0pt}sgf{\isacharunderscore}{\kern0pt}gfix}\ {\isacharbraceleft}{\kern0pt}{\isadigit{1}}{\isadigit{0}}{\isacharcomma}{\kern0pt}\ {\isadigit{1}}{\isadigit{1}}{\isacharcomma}{\kern0pt}\ {\isadigit{1}}{\isadigit{2}}{\isacharcomma}{\kern0pt}\ {\isadigit{1}}{\isadigit{3}}{\isacharbraceright}{\kern0pt}\ \isaconst{sgl{\isacharunderscore}{\kern0pt}ar{\isadigit{0}}}{\isacharparenright}{\kern0pt}\ {\isacharparenleft}{\kern0pt}{\isasymlambda}{\isacharunderscore}{\kern0pt}\ {\isacharunderscore}{\kern0pt}{\isachardot}{\kern0pt}\ {\isacharbrackleft}{\kern0pt}{\isacharbrackright}{\kern0pt}{\isacharparenright}{\kern0pt}{\isacharparenright}{\kern0pt}\ \isabound{{\isasymGamma}}\ \isabound{c}{\isacharparenright}{\kern0pt}}%
}%
\SNIP{SIGA-Paper-Statements:context:gi+3-0}{%
\isakeywordONE{context}\isamarkupfalse%
\ gi%
}%
\SNIP{SIGA-Paper-Statements:thm:sgs-not-WF-oOpC-0}{%
\isakeywordONE{thm}\isamarkupfalse%
\ sgs{\isacharunderscore}{\kern0pt}not{\isacharunderscore}{\kern0pt}WF{\isacharunderscore}{\kern0pt}oOpC%
\isanewline%
}%
\SNIP{SIGA-Paper-Statements:thm:sgs-not-WF-oOpC-1}{%
\isa{{\isasymnot}\ {\isasymemptyset}\ {\isasymturnstile}\ \isaconst{rga{\isachardot}{\kern0pt}trmWF}\ \isaconst{rga{\isachardot}{\kern0pt}trmNatD}\ \isaconst{rga{\isachardot}{\kern0pt}oOpC}}%
}%
\SNIP{SIGA-Paper-Statements:context:rga+15-0}{%
\isakeywordONE{context}\isamarkupfalse%
\ rga%
}%
\SNIP{SIGA-Paper-Statements:thm:sgq-ante0-def-0}{%
\isakeywordONE{thm}\isamarkupfalse%
\ sgq{\isacharunderscore}{\kern0pt}ante{\isadigit{0}}{\isacharunderscore}{\kern0pt}def%
\isanewline%
}%
\SNIP{SIGA-Paper-Statements:thm:sgq-ante0-def-1}{%
\isa{\isaconst{sgq{\isacharunderscore}{\kern0pt}ante{\isadigit{0}}}\ {\isasymequiv}\ \isaconst{sgq{\isacharunderscore}{\kern0pt}ab{\isachardot}{\kern0pt}sgq{\isacharunderscore}{\kern0pt}ante}\ {\isacharparenleft}{\kern0pt}\isaconst{cmp}\ \isaconst{otqVIdx}\ \isactrlbold {\isasymcdot}\ \isactrlbold {\isadigit{0}}{\isacharparenright}{\kern0pt}\ {\isacharparenleft}{\kern0pt}\isaconst{cmp}\ \isaconst{isQIdx}\ \isactrlbold {\isasymcdot}\ \isactrlbold {\isadigit{0}}{\isacharparenright}{\kern0pt}\ {\isacharparenleft}{\kern0pt}\isaconst{cmp}\ \isaconst{otqHlIdx}{\isacharparenright}{\kern0pt}\ {\isacharparenleft}{\kern0pt}\isaconst{cmp}\ \isaconst{otqOpIdx}{\isacharparenright}{\kern0pt}\ {\isacharparenleft}{\kern0pt}\isaconst{cmp}\ \isaconst{otqCmVIdx}{\isacharparenright}{\kern0pt}\ {\isacharparenleft}{\kern0pt}\isaconst{cmp}\ \isaconst{otqLeIdx}{\isacharparenright}{\kern0pt}\ {\isacharparenleft}{\kern0pt}\isaconst{pkR}\ {\isacharparenleft}{\kern0pt}\isaconst{pjLtIdx}\ \isaconst{otqVIdx}\ \isaconst{otq{\isadigit{3}}Idx}{\isacharparenright}{\kern0pt}{\isacharparenright}{\kern0pt}}%
}%
\SNIP{SIGA-Paper-Statements:thm:sgq-acc-all-0}{%
\isakeywordONE{thm}\isamarkupfalse%
\ sgq{\isacharunderscore}{\kern0pt}acc{\isacharunderscore}{\kern0pt}all%
\isanewline%
}%
\SNIP{SIGA-Paper-Statements:thm:sgq-acc-all-1}{%
\isa{\isaconst{prf{\isacharunderscore}{\kern0pt}derives{\isachardot}{\kern0pt}entails}\ {\isacharparenleft}{\kern0pt}\isaconst{sri{\isacharunderscore}{\kern0pt}host{\isachardot}{\kern0pt}sri{\isacharunderscore}{\kern0pt}derives}\ {\isacharbraceleft}{\kern0pt}{\isadigit{1}}{\isadigit{0}}{\isacharcomma}{\kern0pt}\ {\isadigit{1}}{\isadigit{1}}{\isacharcomma}{\kern0pt}\ {\isadigit{1}}{\isadigit{2}}{\isacharcomma}{\kern0pt}\ {\isadigit{1}}{\isadigit{3}}{\isacharbraceright}{\kern0pt}\ \isaconst{sgl{\isacharunderscore}{\kern0pt}ar{\isadigit{0}}}\ \isaconst{sgq{\isacharunderscore}{\kern0pt}ante{\isadigit{0}}}\ {\isacharparenleft}{\kern0pt}\isaconst{sri{\isacharunderscore}{\kern0pt}tab{\isachardot}{\kern0pt}sgf{\isacharunderscore}{\kern0pt}gfix}\ {\isacharbraceleft}{\kern0pt}{\isadigit{1}}{\isadigit{0}}{\isacharcomma}{\kern0pt}\ {\isadigit{1}}{\isadigit{1}}{\isacharcomma}{\kern0pt}\ {\isadigit{1}}{\isadigit{2}}{\isacharcomma}{\kern0pt}\ {\isadigit{1}}{\isadigit{3}}{\isacharbraceright}{\kern0pt}\ \isaconst{sgl{\isacharunderscore}{\kern0pt}ar{\isadigit{0}}}{\isacharparenright}{\kern0pt}\ {\isacharparenleft}{\kern0pt}{\isasymlambda}{\isacharunderscore}{\kern0pt}\ {\isacharunderscore}{\kern0pt}{\isachardot}{\kern0pt}\ {\isacharbrackleft}{\kern0pt}{\isacharbrackright}{\kern0pt}{\isacharparenright}{\kern0pt}{\isacharparenright}{\kern0pt}\ {\isasymemptyset}\ {\isacharparenleft}{\kern0pt}\isactrlbold A\ \isactrlbold {\isasymcdot}\ {\isacharparenleft}{\kern0pt}\isactrlbold {\isasymlambda}\isaconst{sri{\isacharunderscore}{\kern0pt}acc}\ {\isacharparenleft}{\kern0pt}\isaconst{pkR}\ {\isacharparenleft}{\kern0pt}\isaconst{pjLtIdx}\ \isaconst{otqVIdx}\ \isaconst{otq{\isadigit{3}}Idx}{\isacharparenright}{\kern0pt}{\isacharparenright}{\kern0pt}\ \isactrlbold {\isasymcdot}\ \isactrlbold v\isactrlsub {\isadigit{0}}{\isacharparenright}{\kern0pt}{\isacharparenright}{\kern0pt}}%
}%
\SNIP{SIGA-Paper-Statements:thm:sgq-wf-0}{%
\isakeywordONE{thm}\isamarkupfalse%
\ sgq{\isacharunderscore}{\kern0pt}wf%
\isanewline%
}%
\SNIP{SIGA-Paper-Statements:thm:sgq-wf-1}{%
\isa{\isaconst{wf{\isacharunderscore}{\kern0pt}on}\ \isactrlbold {\isasymnat}\ {\isacharbraceleft}{\kern0pt}{\isacharparenleft}{\kern0pt}\isabound{x}{\isacharcomma}{\kern0pt}\ \isabound{y}{\isacharparenright}{\kern0pt}{\isachardot}{\kern0pt}\ \isaconst{pk{\isacharunderscore}{\kern0pt}lt}\ {\isacharparenleft}{\kern0pt}\isaconst{pjLtIdx}\ \isaconst{otqVIdx}\ \isaconst{otq{\isadigit{3}}Idx}{\isacharparenright}{\kern0pt}\ \isabound{x}\ \isabound{y}{\isacharbraceright}{\kern0pt}}%
}%
\SNIP{SIGA-Paper-Statements:thm:sgq-wf-terms-0}{%
\isakeywordONE{thm}\isamarkupfalse%
\ sgq{\isacharunderscore}{\kern0pt}wf{\isacharunderscore}{\kern0pt}terms%
\isanewline%
}%
\SNIP{SIGA-Paper-Statements:thm:sgq-wf-terms-1}{%
\isa{\isaconst{wf}\ {\isacharbraceleft}{\kern0pt}{\isacharparenleft}{\kern0pt}\isabound{x}{\isacharcomma}{\kern0pt}\ \isabound{y}{\isacharparenright}{\kern0pt}{\isachardot}{\kern0pt}\ \isaconst{otq{\isacharunderscore}{\kern0pt}lev}\ \isabound{x}\ {\isasymand}\ \isaconst{otq{\isacharunderscore}{\kern0pt}lev}\ \isabound{y}\ {\isasymand}\ \isaconst{otq{\isacharunderscore}{\kern0pt}lt}\ \isabound{x}\ \isabound{y}{\isacharbraceright}{\kern0pt}}%
}%
\SNIP{SIGA-Paper-Statements:thm:otq-wf-cnt-0}{%
\isakeywordONE{thm}\isamarkupfalse%
\ otq{\isacharunderscore}{\kern0pt}wf{\isacharunderscore}{\kern0pt}cnt%
\isanewline%
}%
\SNIP{SIGA-Paper-Statements:thm:otq-wf-cnt-1}{%
\isa{\isaconst{wfp}\ \isaconst{otq{\isacharunderscore}{\kern0pt}levR}}%
}%
\SNIP{SIGA-Paper-Statements:context:rga+16-0}{%
\isakeywordONE{context}\isamarkupfalse%
\ rga%
}%
\SNIP{SIGA-Paper-Statements:thm:sgcw-WF-q-0}{%
\isakeywordONE{thm}\isamarkupfalse%
\ sgcw{\isacharunderscore}{\kern0pt}WF{\isacharunderscore}{\kern0pt}q%
\isanewline%
}%
\SNIP{SIGA-Paper-Statements:thm:sgcw-WF-q-1}{%
\isa{\isaconst{prf{\isacharunderscore}{\kern0pt}derives{\isachardot}{\kern0pt}entails}\ {\isacharparenleft}{\kern0pt}\isaconst{sri{\isacharunderscore}{\kern0pt}host{\isachardot}{\kern0pt}sri{\isacharunderscore}{\kern0pt}derives}\ {\isacharbraceleft}{\kern0pt}{\isadigit{1}}{\isadigit{0}}{\isacharcomma}{\kern0pt}\ {\isadigit{1}}{\isadigit{1}}{\isacharcomma}{\kern0pt}\ {\isadigit{1}}{\isadigit{2}}{\isacharcomma}{\kern0pt}\ {\isadigit{1}}{\isadigit{3}}{\isacharbraceright}{\kern0pt}\ \isaconst{sgl{\isacharunderscore}{\kern0pt}ar{\isadigit{0}}}\ \isaconst{sgq{\isacharunderscore}{\kern0pt}ante{\isadigit{0}}}\ {\isacharparenleft}{\kern0pt}\isaconst{sri{\isacharunderscore}{\kern0pt}tab{\isachardot}{\kern0pt}sgf{\isacharunderscore}{\kern0pt}gfix}\ {\isacharbraceleft}{\kern0pt}{\isadigit{1}}{\isadigit{0}}{\isacharcomma}{\kern0pt}\ {\isadigit{1}}{\isadigit{1}}{\isacharcomma}{\kern0pt}\ {\isadigit{1}}{\isadigit{2}}{\isacharcomma}{\kern0pt}\ {\isadigit{1}}{\isadigit{3}}{\isacharbraceright}{\kern0pt}\ \isaconst{sgl{\isacharunderscore}{\kern0pt}ar{\isadigit{0}}}{\isacharparenright}{\kern0pt}\ {\isacharparenleft}{\kern0pt}{\isasymlambda}{\isacharunderscore}{\kern0pt}\ {\isacharunderscore}{\kern0pt}{\isachardot}{\kern0pt}\ {\isacharbrackleft}{\kern0pt}{\isacharbrackright}{\kern0pt}{\isacharparenright}{\kern0pt}{\isacharparenright}{\kern0pt}\ {\isasymemptyset}\ {\isacharparenleft}{\kern0pt}\isaconst{trmWF}\ \isaconst{trmNatD}\ {\isacharparenleft}{\kern0pt}\isaconst{pkR}\ {\isacharparenleft}{\kern0pt}\isaconst{pjLtIdx}\ \isaconst{otqVIdx}\ \isaconst{otq{\isadigit{3}}Idx}{\isacharparenright}{\kern0pt}{\isacharparenright}{\kern0pt}{\isacharparenright}{\kern0pt}}%
}%
\SNIP{SIGA-Paper-Statements:thm:sgs-rel-sgq-0}{%
\isakeywordONE{thm}\isamarkupfalse%
\ sgs{\isacharunderscore}{\kern0pt}rel{\isacharunderscore}{\kern0pt}sgq%
\isanewline%
}%
\SNIP{SIGA-Paper-Statements:thm:sgs-rel-sgq-1}{%
\isa{{\isasymlbrakk}\isaconst{veb{\isacharunderscore}{\kern0pt}valid}\ \isavar{s}{\isacharsemicolon}{\kern0pt}\ \isaconst{veb{\isacharunderscore}{\kern0pt}valid}\ \isavar{x}{\isacharsemicolon}{\kern0pt}\ \isaconst{veb{\isacharunderscore}{\kern0pt}lt}\ \isavar{s}\ \isavar{x}{\isacharsemicolon}{\kern0pt}\ \isaconst{veb{\isacharunderscore}{\kern0pt}lt}\ \isavar{x}\ \isaconst{veb{\isacharunderscore}{\kern0pt}pw}{\isasymrbrakk}\ {\isasymLongrightarrow}\ {\isacharparenleft}{\kern0pt}\isaconst{otq{\isacharunderscore}{\kern0pt}code}\ {\isacharparenleft}{\kern0pt}\isaconst{otq{\isacharunderscore}{\kern0pt}emb}\ {\isacharparenleft}{\kern0pt}\isaconst{sgs{\isacharunderscore}{\kern0pt}h}\ \isavar{s}{\isacharparenright}{\kern0pt}{\isacharparenright}{\kern0pt}{\isacharcomma}{\kern0pt}\ \isaconst{otq{\isacharunderscore}{\kern0pt}code}\ {\isacharparenleft}{\kern0pt}\isaconst{otq{\isacharunderscore}{\kern0pt}emb}\ {\isacharparenleft}{\kern0pt}\isaconst{sgs{\isacharunderscore}{\kern0pt}h}\ \isavar{x}{\isacharparenright}{\kern0pt}{\isacharparenright}{\kern0pt}{\isacharparenright}{\kern0pt}\ {\isasymin}\ \isaconst{accRelN}\ {\isacharparenleft}{\kern0pt}\isaconst{pkR}\ {\isacharparenleft}{\kern0pt}\isaconst{pjLtIdx}\ \isaconst{otqVIdx}\ \isaconst{otq{\isadigit{3}}Idx}{\isacharparenright}{\kern0pt}{\isacharparenright}{\kern0pt}}%
}%
\SNIP{SIGA-Paper-Statements:context:gi+4-0}{%
\isakeywordONE{context}\isamarkupfalse%
\ gi%
}%
\SNIP{SIGA-Paper-Statements:thm:sgs-not-WF-sgq-0}{%
\isakeywordONE{thm}\isamarkupfalse%
\ sgs{\isacharunderscore}{\kern0pt}not{\isacharunderscore}{\kern0pt}WF{\isacharunderscore}{\kern0pt}sgq%
\isanewline%
}%
\SNIP{SIGA-Paper-Statements:thm:sgs-not-WF-sgq-1}{%
\isa{{\isasymnot}\ {\isasymemptyset}\ {\isasymturnstile}\ \isaconst{rga{\isachardot}{\kern0pt}trmWF}\ \isaconst{rga{\isachardot}{\kern0pt}trmNatD}\ {\isacharparenleft}{\kern0pt}\isaconst{rga{\isachardot}{\kern0pt}pkR}\ {\isacharparenleft}{\kern0pt}\isaconst{rga{\isachardot}{\kern0pt}pjLtIdx}\ \isaconst{rga{\isachardot}{\kern0pt}otqVIdx}\ \isaconst{rga{\isachardot}{\kern0pt}otq{\isadigit{3}}Idx}{\isacharparenright}{\kern0pt}{\isacharparenright}{\kern0pt}}%
}%
\SNIP{SIGA-Paper-Statements:thm:sgs-not-acc-sgq-0}{%
\isakeywordONE{thm}\isamarkupfalse%
\ sgs{\isacharunderscore}{\kern0pt}not{\isacharunderscore}{\kern0pt}acc{\isacharunderscore}{\kern0pt}sgq%
\isanewline%
}%
\SNIP{SIGA-Paper-Statements:thm:sgs-not-acc-sgq-1}{%
\isa{{\isasymnot}\ {\isasymemptyset}\ {\isasymturnstile}\ \isactrlbold A\ \isactrlbold {\isasymcdot}\ {\isacharparenleft}{\kern0pt}\isactrlbold {\isasymlambda}\isaconst{rga{\isachardot}{\kern0pt}sri{\isacharunderscore}{\kern0pt}acc}\ {\isacharparenleft}{\kern0pt}\isaconst{rga{\isachardot}{\kern0pt}pkR}\ {\isacharparenleft}{\kern0pt}\isaconst{rga{\isachardot}{\kern0pt}pjLtIdx}\ \isaconst{rga{\isachardot}{\kern0pt}otqVIdx}\ \isaconst{rga{\isachardot}{\kern0pt}otq{\isadigit{3}}Idx}{\isacharparenright}{\kern0pt}{\isacharparenright}{\kern0pt}\ \isactrlbold {\isasymcdot}\ \isactrlbold v\isactrlsub {\isadigit{0}}{\isacharparenright}{\kern0pt}}%
}%
\SNIP{SIGA-Paper-Statements:context:rga+17-0}{%
\isakeywordONE{context}\isamarkupfalse%
\ rga%
}%
\SNIP{SIGA-Paper-Statements:thm:sgs-separation-q-0}{%
\isakeywordONE{thm}\isamarkupfalse%
\ sgs{\isacharunderscore}{\kern0pt}separation{\isacharunderscore}{\kern0pt}q%
\isanewline%
}%
\SNIP{SIGA-Paper-Statements:thm:sgs-separation-q-1}{%
\isa{\isaconst{prf{\isacharunderscore}{\kern0pt}derives{\isachardot}{\kern0pt}entails}\ {\isacharparenleft}{\kern0pt}\isaconst{sri{\isacharunderscore}{\kern0pt}host{\isachardot}{\kern0pt}sri{\isacharunderscore}{\kern0pt}derives}\ {\isacharbraceleft}{\kern0pt}{\isadigit{1}}{\isadigit{0}}{\isacharcomma}{\kern0pt}\ {\isadigit{1}}{\isadigit{1}}{\isacharcomma}{\kern0pt}\ {\isadigit{1}}{\isadigit{2}}{\isacharcomma}{\kern0pt}\ {\isadigit{1}}{\isadigit{3}}{\isacharbraceright}{\kern0pt}\ \isaconst{sgl{\isacharunderscore}{\kern0pt}ar{\isadigit{0}}}\ \isaconst{sgq{\isacharunderscore}{\kern0pt}ante{\isadigit{0}}}\ {\isacharparenleft}{\kern0pt}\isaconst{sri{\isacharunderscore}{\kern0pt}tab{\isachardot}{\kern0pt}sgf{\isacharunderscore}{\kern0pt}gfix}\ {\isacharbraceleft}{\kern0pt}{\isadigit{1}}{\isadigit{0}}{\isacharcomma}{\kern0pt}\ {\isadigit{1}}{\isadigit{1}}{\isacharcomma}{\kern0pt}\ {\isadigit{1}}{\isadigit{2}}{\isacharcomma}{\kern0pt}\ {\isadigit{1}}{\isadigit{3}}{\isacharbraceright}{\kern0pt}\ \isaconst{sgl{\isacharunderscore}{\kern0pt}ar{\isadigit{0}}}{\isacharparenright}{\kern0pt}\ {\isacharparenleft}{\kern0pt}{\isasymlambda}{\isacharunderscore}{\kern0pt}\ {\isacharunderscore}{\kern0pt}{\isachardot}{\kern0pt}\ {\isacharbrackleft}{\kern0pt}{\isacharbrackright}{\kern0pt}{\isacharparenright}{\kern0pt}{\isacharparenright}{\kern0pt}\ {\isasymemptyset}\ {\isacharparenleft}{\kern0pt}\isaconst{trmWF}\ \isaconst{trmNatD}\ {\isacharparenleft}{\kern0pt}\isaconst{pkR}\ {\isacharparenleft}{\kern0pt}\isaconst{pjLtIdx}\ \isaconst{otqVIdx}\ \isaconst{otq{\isadigit{3}}Idx}{\isacharparenright}{\kern0pt}{\isacharparenright}{\kern0pt}{\isacharparenright}{\kern0pt}\ {\isasymand}\ {\isasymnot}\ \isaconst{prf{\isacharunderscore}{\kern0pt}derives{\isachardot}{\kern0pt}entails}\ \isaconst{gi{\isachardot}{\kern0pt}derives}\ {\isasymemptyset}\ {\isacharparenleft}{\kern0pt}\isaconst{trmWF}\ \isaconst{trmNatD}\ {\isacharparenleft}{\kern0pt}\isaconst{pkR}\ {\isacharparenleft}{\kern0pt}\isaconst{pjLtIdx}\ \isaconst{otqVIdx}\ \isaconst{otq{\isadigit{3}}Idx}{\isacharparenright}{\kern0pt}{\isacharparenright}{\kern0pt}{\isacharparenright}{\kern0pt}\ {\isasymand}\ {\isacharparenleft}{\kern0pt}{\isasymforall}\isabound{{\isasymGamma}}\ \isabound{c}{\isachardot}{\kern0pt}\ \isaconst{prf{\isacharunderscore}{\kern0pt}derives{\isachardot}{\kern0pt}entails}\ \isaconst{gi{\isachardot}{\kern0pt}derives}\ \isabound{{\isasymGamma}}\ \isabound{c}\ {\isasymlongrightarrow}\ \isaconst{prf{\isacharunderscore}{\kern0pt}derives{\isachardot}{\kern0pt}entails}\ {\isacharparenleft}{\kern0pt}\isaconst{sri{\isacharunderscore}{\kern0pt}host{\isachardot}{\kern0pt}sri{\isacharunderscore}{\kern0pt}derives}\ {\isacharbraceleft}{\kern0pt}{\isadigit{1}}{\isadigit{0}}{\isacharcomma}{\kern0pt}\ {\isadigit{1}}{\isadigit{1}}{\isacharcomma}{\kern0pt}\ {\isadigit{1}}{\isadigit{2}}{\isacharcomma}{\kern0pt}\ {\isadigit{1}}{\isadigit{3}}{\isacharbraceright}{\kern0pt}\ \isaconst{sgl{\isacharunderscore}{\kern0pt}ar{\isadigit{0}}}\ \isaconst{sgq{\isacharunderscore}{\kern0pt}ante{\isadigit{0}}}\ {\isacharparenleft}{\kern0pt}\isaconst{sri{\isacharunderscore}{\kern0pt}tab{\isachardot}{\kern0pt}sgf{\isacharunderscore}{\kern0pt}gfix}\ {\isacharbraceleft}{\kern0pt}{\isadigit{1}}{\isadigit{0}}{\isacharcomma}{\kern0pt}\ {\isadigit{1}}{\isadigit{1}}{\isacharcomma}{\kern0pt}\ {\isadigit{1}}{\isadigit{2}}{\isacharcomma}{\kern0pt}\ {\isadigit{1}}{\isadigit{3}}{\isacharbraceright}{\kern0pt}\ \isaconst{sgl{\isacharunderscore}{\kern0pt}ar{\isadigit{0}}}{\isacharparenright}{\kern0pt}\ {\isacharparenleft}{\kern0pt}{\isasymlambda}{\isacharunderscore}{\kern0pt}\ {\isacharunderscore}{\kern0pt}{\isachardot}{\kern0pt}\ {\isacharbrackleft}{\kern0pt}{\isacharbrackright}{\kern0pt}{\isacharparenright}{\kern0pt}{\isacharparenright}{\kern0pt}\ \isabound{{\isasymGamma}}\ \isabound{c}{\isacharparenright}{\kern0pt}}%
}%
\SNIP{SIGA-Paper-Statements:thm:sgs-separation-acc-q-0}{%
\isakeywordONE{thm}\isamarkupfalse%
\ sgs{\isacharunderscore}{\kern0pt}separation{\isacharunderscore}{\kern0pt}acc{\isacharunderscore}{\kern0pt}q%
\isanewline%
}%
\SNIP{SIGA-Paper-Statements:thm:sgs-separation-acc-q-1}{%
\isa{\isaconst{prf{\isacharunderscore}{\kern0pt}derives{\isachardot}{\kern0pt}entails}\ {\isacharparenleft}{\kern0pt}\isaconst{sri{\isacharunderscore}{\kern0pt}host{\isachardot}{\kern0pt}sri{\isacharunderscore}{\kern0pt}derives}\ {\isacharbraceleft}{\kern0pt}{\isadigit{1}}{\isadigit{0}}{\isacharcomma}{\kern0pt}\ {\isadigit{1}}{\isadigit{1}}{\isacharcomma}{\kern0pt}\ {\isadigit{1}}{\isadigit{2}}{\isacharcomma}{\kern0pt}\ {\isadigit{1}}{\isadigit{3}}{\isacharbraceright}{\kern0pt}\ \isaconst{sgl{\isacharunderscore}{\kern0pt}ar{\isadigit{0}}}\ \isaconst{sgq{\isacharunderscore}{\kern0pt}ante{\isadigit{0}}}\ {\isacharparenleft}{\kern0pt}\isaconst{sri{\isacharunderscore}{\kern0pt}tab{\isachardot}{\kern0pt}sgf{\isacharunderscore}{\kern0pt}gfix}\ {\isacharbraceleft}{\kern0pt}{\isadigit{1}}{\isadigit{0}}{\isacharcomma}{\kern0pt}\ {\isadigit{1}}{\isadigit{1}}{\isacharcomma}{\kern0pt}\ {\isadigit{1}}{\isadigit{2}}{\isacharcomma}{\kern0pt}\ {\isadigit{1}}{\isadigit{3}}{\isacharbraceright}{\kern0pt}\ \isaconst{sgl{\isacharunderscore}{\kern0pt}ar{\isadigit{0}}}{\isacharparenright}{\kern0pt}\ {\isacharparenleft}{\kern0pt}{\isasymlambda}{\isacharunderscore}{\kern0pt}\ {\isacharunderscore}{\kern0pt}{\isachardot}{\kern0pt}\ {\isacharbrackleft}{\kern0pt}{\isacharbrackright}{\kern0pt}{\isacharparenright}{\kern0pt}{\isacharparenright}{\kern0pt}\ {\isasymemptyset}\ {\isacharparenleft}{\kern0pt}\isactrlbold A\ \isactrlbold {\isasymcdot}\ {\isacharparenleft}{\kern0pt}\isactrlbold {\isasymlambda}\isaconst{sri{\isacharunderscore}{\kern0pt}acc}\ {\isacharparenleft}{\kern0pt}\isaconst{pkR}\ {\isacharparenleft}{\kern0pt}\isaconst{pjLtIdx}\ \isaconst{otqVIdx}\ \isaconst{otq{\isadigit{3}}Idx}{\isacharparenright}{\kern0pt}{\isacharparenright}{\kern0pt}\ \isactrlbold {\isasymcdot}\ \isactrlbold v\isactrlsub {\isadigit{0}}{\isacharparenright}{\kern0pt}{\isacharparenright}{\kern0pt}\ {\isasymand}\ {\isasymnot}\ \isaconst{prf{\isacharunderscore}{\kern0pt}derives{\isachardot}{\kern0pt}entails}\ \isaconst{gi{\isachardot}{\kern0pt}derives}\ {\isasymemptyset}\ {\isacharparenleft}{\kern0pt}\isactrlbold A\ \isactrlbold {\isasymcdot}\ {\isacharparenleft}{\kern0pt}\isactrlbold {\isasymlambda}\isaconst{sri{\isacharunderscore}{\kern0pt}acc}\ {\isacharparenleft}{\kern0pt}\isaconst{pkR}\ {\isacharparenleft}{\kern0pt}\isaconst{pjLtIdx}\ \isaconst{otqVIdx}\ \isaconst{otq{\isadigit{3}}Idx}{\isacharparenright}{\kern0pt}{\isacharparenright}{\kern0pt}\ \isactrlbold {\isasymcdot}\ \isactrlbold v\isactrlsub {\isadigit{0}}{\isacharparenright}{\kern0pt}{\isacharparenright}{\kern0pt}\ {\isasymand}\ {\isacharparenleft}{\kern0pt}{\isasymforall}\isabound{{\isasymGamma}}\ \isabound{c}{\isachardot}{\kern0pt}\ \isaconst{prf{\isacharunderscore}{\kern0pt}derives{\isachardot}{\kern0pt}entails}\ \isaconst{gi{\isachardot}{\kern0pt}derives}\ \isabound{{\isasymGamma}}\ \isabound{c}\ {\isasymlongrightarrow}\ \isaconst{prf{\isacharunderscore}{\kern0pt}derives{\isachardot}{\kern0pt}entails}\ {\isacharparenleft}{\kern0pt}\isaconst{sri{\isacharunderscore}{\kern0pt}host{\isachardot}{\kern0pt}sri{\isacharunderscore}{\kern0pt}derives}\ {\isacharbraceleft}{\kern0pt}{\isadigit{1}}{\isadigit{0}}{\isacharcomma}{\kern0pt}\ {\isadigit{1}}{\isadigit{1}}{\isacharcomma}{\kern0pt}\ {\isadigit{1}}{\isadigit{2}}{\isacharcomma}{\kern0pt}\ {\isadigit{1}}{\isadigit{3}}{\isacharbraceright}{\kern0pt}\ \isaconst{sgl{\isacharunderscore}{\kern0pt}ar{\isadigit{0}}}\ \isaconst{sgq{\isacharunderscore}{\kern0pt}ante{\isadigit{0}}}\ {\isacharparenleft}{\kern0pt}\isaconst{sri{\isacharunderscore}{\kern0pt}tab{\isachardot}{\kern0pt}sgf{\isacharunderscore}{\kern0pt}gfix}\ {\isacharbraceleft}{\kern0pt}{\isadigit{1}}{\isadigit{0}}{\isacharcomma}{\kern0pt}\ {\isadigit{1}}{\isadigit{1}}{\isacharcomma}{\kern0pt}\ {\isadigit{1}}{\isadigit{2}}{\isacharcomma}{\kern0pt}\ {\isadigit{1}}{\isadigit{3}}{\isacharbraceright}{\kern0pt}\ \isaconst{sgl{\isacharunderscore}{\kern0pt}ar{\isadigit{0}}}{\isacharparenright}{\kern0pt}\ {\isacharparenleft}{\kern0pt}{\isasymlambda}{\isacharunderscore}{\kern0pt}\ {\isacharunderscore}{\kern0pt}{\isachardot}{\kern0pt}\ {\isacharbrackleft}{\kern0pt}{\isacharbrackright}{\kern0pt}{\isacharparenright}{\kern0pt}{\isacharparenright}{\kern0pt}\ \isabound{{\isasymGamma}}\ \isabound{c}{\isacharparenright}{\kern0pt}}%
}%
\SNIP{SIGA-Paper-Statements:thm:cEq01-def-0}{%
\isakeywordONE{thm}\isamarkupfalse%
\ cEq{\isadigit{0}}{\isadigit{1}}{\isacharunderscore}{\kern0pt}def%
\isanewline%
}%
\SNIP{SIGA-Paper-Statements:thm:cEq01-def-1}{%
\isa{\isaconst{cEq{\isadigit{0}}{\isadigit{1}}}\ {\isasymequiv}\ \isactrlbold n{\isasymlbrace}\isactrlbold {\isadigit{0}}\ \isactrlbold {\isacharequal}{\kern0pt}\ \isactrlbold n\isaconst{Suc}\ {\isadigit{0}}{\isasymrbrace}}%
}%
\SNIP{SIGA-Paper-Statements:thm:ConIGA-def-0}{%
\isakeywordONE{thm}\isamarkupfalse%
\ ConIGA{\isacharunderscore}{\kern0pt}def%
\isanewline%
}%
\SNIP{SIGA-Paper-Statements:thm:ConIGA-def-1}{%
\isa{\isaconst{ConIGA}\ {\isasymequiv}\ \isactrlbold A\ \isactrlbold {\isasymcdot}\ {\isacharparenleft}{\kern0pt}\isactrlbold {\isasymlambda}{\isacharparenleft}{\kern0pt}\isactrlbold {\isasymnot}\isaconst{iChkD}\ {\isacharparenleft}{\kern0pt}\isaconst{drvChkIdxG}\ {\isacharparenleft}{\kern0pt}\isaconst{drvChkList}\ {\isacharat}{\kern0pt}\ {\isacharbrackleft}{\kern0pt}\isaconst{chkGfixIdx}{\isacharbrackright}{\kern0pt}{\isacharparenright}{\kern0pt}{\isacharparenright}{\kern0pt}\ \isactrlbold v\isactrlsub {\isadigit{0}}\ \isaconst{cEq{\isadigit{0}}{\isadigit{1}}}{\isacharparenright}{\kern0pt}{\isacharparenright}{\kern0pt}}%
}%
\SNIP{SIGA-Paper-Statements:thm:trmTr-def-0}{%
\isakeywordONE{thm}\isamarkupfalse%
\ trmTr{\isacharunderscore}{\kern0pt}def%
\isanewline%
}%
\SNIP{SIGA-Paper-Statements:thm:trmTr-def-1}{%
\isa{\isaconst{trmTr}\ {\isasymequiv}\ \isaconst{trmGfix}\ \isaconst{trPhi}}%
}%
\SNIP{SIGA-Paper-Statements:thm:HypT-def-0}{%
\isakeywordONE{thm}\isamarkupfalse%
\ HypT{\isacharunderscore}{\kern0pt}def%
\isanewline%
}%
\SNIP{SIGA-Paper-Statements:thm:HypT-def-1}{%
\isa{\isaconst{HypT}\ \isavar{Tt}\ \isavar{z}\ \isavar{H}\ {\isasymequiv}\ \isactrlbold A\ \isactrlbold {\isasymcdot}\ {\isacharparenleft}{\kern0pt}\isactrlbold {\isasymlambda}{\isacharparenleft}{\kern0pt}\isaconst{gapSub}\ {\isacharparenleft}{\kern0pt}\isactrlbold S\ \isactrlbold v\isactrlsub {\isadigit{0}}{\isacharparenright}{\kern0pt}\ {\isacharparenleft}{\kern0pt}\isaconst{cmp}\ \isaconst{length{\isacharunderscore}{\kern0pt}encIdx}\ \isactrlbold {\isasymcdot}\ {\isacharparenleft}{\kern0pt}{\isasymupharpoonleft}\isavar{H}{\isacharparenright}{\kern0pt}\ \isactrlbold {\isasymcdot}\ {\isacharparenleft}{\kern0pt}{\isasymupharpoonleft}\isavar{H}{\isacharparenright}{\kern0pt}{\isacharparenright}{\kern0pt}\ \isactrlbold {\isacharequal}{\kern0pt}\ \isactrlbold {\isadigit{0}}\ \isactrlbold {\isasymlongrightarrow}\ \isaconst{tV}\ \isavar{Tt}\ {\isacharparenleft}{\kern0pt}\isaconst{iSubM}\ {\isacharparenleft}{\kern0pt}{\isasymupharpoonleft}\isavar{z}{\isacharparenright}{\kern0pt}\ {\isacharparenleft}{\kern0pt}\isaconst{lstIdx}\ {\isacharparenleft}{\kern0pt}{\isasymupharpoonleft}\isavar{H}{\isacharparenright}{\kern0pt}\ \isactrlbold v\isactrlsub {\isadigit{0}}{\isacharparenright}{\kern0pt}{\isacharparenright}{\kern0pt}\ {\isacharparenleft}{\kern0pt}\isactrlbold n\isaconst{Suc}\ {\isadigit{0}}{\isacharparenright}{\kern0pt}{\isacharparenright}{\kern0pt}{\isacharparenright}{\kern0pt}}%
}%
\SNIP{SIGA-Paper-Statements:thm:c3-ante-def-0}{%
\isakeywordONE{thm}\isamarkupfalse%
\ c{\isadigit{3}}{\isacharunderscore}{\kern0pt}ante{\isacharunderscore}{\kern0pt}def%
\isanewline%
}%
\SNIP{SIGA-Paper-Statements:thm:c3-ante-def-1}{%
\isa{\isaconst{c{\isadigit{3}}{\isacharunderscore}{\kern0pt}ante}\ \isavar{k}\ \isavar{ts}\ {\isasymequiv}\ if\ \isavar{k}\ {\isacharequal}{\kern0pt}\ {\isadigit{1}}{\isadigit{0}}\ then\ \isaconst{trmTr}\ \isactrlbold {\isasymcdot}\ \isaconst{hd}\ \isavar{ts}\ else\ \isaconst{HypT}\ \isaconst{trmTr}\ {\isacharparenleft}{\kern0pt}\isaconst{hd}\ \isavar{ts}{\isacharparenright}{\kern0pt}\ {\isacharparenleft}{\kern0pt}\isaconst{hd}\ {\isacharparenleft}{\kern0pt}\isaconst{tl}\ \isavar{ts}{\isacharparenright}{\kern0pt}{\isacharparenright}{\kern0pt}}%
}%
\SNIP{SIGA-Paper-Statements:thm:c3-ar-def-0}{%
\isakeywordONE{thm}\isamarkupfalse%
\ c{\isadigit{3}}{\isacharunderscore}{\kern0pt}ar{\isacharunderscore}{\kern0pt}def%
\isanewline%
}%
\SNIP{SIGA-Paper-Statements:thm:c3-ar-def-1}{%
\isa{\isaconst{c{\isadigit{3}}{\isacharunderscore}{\kern0pt}ar}\ \isavar{k}\ {\isasymequiv}\ if\ \isavar{k}\ {\isacharequal}{\kern0pt}\ {\isadigit{1}}{\isadigit{0}}\ then\ {\isadigit{1}}\ else\ {\isadigit{2}}}%
}%
\SNIP{SIGA-Paper-Statements:thm:c3-exG-def-0}{%
\isakeywordONE{thm}\isamarkupfalse%
\ c{\isadigit{3}}{\isacharunderscore}{\kern0pt}exG{\isacharunderscore}{\kern0pt}def%
\isanewline%
}%
\SNIP{SIGA-Paper-Statements:thm:c3-exG-def-1}{%
\isa{\isaconst{c{\isadigit{3}}{\isacharunderscore}{\kern0pt}exG}\ \isavar{slt}\ \isavar{sR}\ \isavar{E}\ \isavar{ar}\ \isavar{lv}\ \isavar{ante}\ \isavar{X}\ \isavar{kU}\ \isavar{kH}\ {\isasymequiv}\ \isaconst{sgf{\isacharunderscore}{\kern0pt}hostG{\isadigit{0}}}\ \isavar{slt}\ \isavar{sR}\ \isavar{E}\ \isavar{ar}\ \isavar{lv}\ \isavar{ante}\ \isavar{X}\ {\isasymand}\ \isaconst{c{\isadigit{3}}{\isacharunderscore}{\kern0pt}exG{\isacharunderscore}{\kern0pt}axioms}\ \isavar{E}\ \isavar{ar}\ \isavar{ante}\ \isavar{kU}\ \isavar{kH}}%
}%
\SNIP{SIGA-Paper-Statements:thm:c3-exG-axioms-def-0}{%
\isakeywordONE{thm}\isamarkupfalse%
\ c{\isadigit{3}}{\isacharunderscore}{\kern0pt}exG{\isacharunderscore}{\kern0pt}axioms{\isacharunderscore}{\kern0pt}def%
\isanewline%
}%
\SNIP{SIGA-Paper-Statements:thm:c3-exG-axioms-def-1}{%
\isa{\isaconst{c{\isadigit{3}}{\isacharunderscore}{\kern0pt}exG{\isacharunderscore}{\kern0pt}axioms}\ \isavar{E}\ \isavar{ar}\ \isavar{ante}\ \isavar{kU}\ \isavar{kH}\ {\isasymequiv}\ {\isacharparenleft}{\kern0pt}\isavar{kU}\ {\isasymin}\ \isavar{E}\ {\isasymand}\ \isavar{ar}\ \isavar{kU}\ {\isacharequal}{\kern0pt}\ {\isadigit{1}}\ {\isasymand}\ {\isacharparenleft}{\kern0pt}{\isasymforall}\isabound{d}{\isachardot}{\kern0pt}\ \isavar{ante}\ \isavar{kU}\ {\isacharbrackleft}{\kern0pt}\isabound{d}{\isacharbrackright}{\kern0pt}\ {\isacharequal}{\kern0pt}\ \isaconst{gigc{\isachardot}{\kern0pt}trmApp}\ \isaconst{rga{\isachardot}{\kern0pt}trmTr}\ \isabound{d}{\isacharparenright}{\kern0pt}{\isacharparenright}{\kern0pt}\ {\isasymand}\ \isavar{kH}\ {\isasymin}\ \isavar{E}\ {\isasymand}\ \isavar{ar}\ \isavar{kH}\ {\isacharequal}{\kern0pt}\ {\isadigit{2}}\ {\isasymand}\ {\isacharparenleft}{\kern0pt}{\isasymforall}\isabound{z}\ \isabound{h}{\isachardot}{\kern0pt}\ \isavar{ante}\ \isavar{kH}\ {\isacharbrackleft}{\kern0pt}\isabound{z}{\isacharcomma}{\kern0pt}\ \isabound{h}{\isacharbrackright}{\kern0pt}\ {\isacharequal}{\kern0pt}\ \isaconst{rga{\isachardot}{\kern0pt}HypT}\ \isaconst{rga{\isachardot}{\kern0pt}trmTr}\ \isabound{z}\ \isabound{h}{\isacharparenright}{\kern0pt}}%
}%
\SNIP{SIGA-Paper-Statements:thm:c3-ex-def-0}{%
\isakeywordONE{thm}\isamarkupfalse%
\ c{\isadigit{3}}{\isacharunderscore}{\kern0pt}ex{\isacharunderscore}{\kern0pt}def%
\isanewline%
}%
\SNIP{SIGA-Paper-Statements:thm:c3-ex-def-1}{%
\isa{\isaconst{c{\isadigit{3}}{\isacharunderscore}{\kern0pt}ex}\ \isavar{slt}\ \isavar{sR}\ \isavar{E}\ \isavar{ar}\ \isavar{lv}\ \isavar{ante}\ \isavar{kU}\ \isavar{kH}\ {\isasymequiv}\ \isaconst{sgf{\isacharunderscore}{\kern0pt}host{\isadigit{0}}}\ \isavar{slt}\ \isavar{sR}\ \isavar{E}\ \isavar{ar}\ \isavar{lv}\ \isavar{ante}\ {\isasymand}\ \isaconst{c{\isadigit{3}}{\isacharunderscore}{\kern0pt}ex{\isacharunderscore}{\kern0pt}axioms}\ \isavar{E}\ \isavar{ar}\ \isavar{ante}\ \isavar{kU}\ \isavar{kH}}%
}%
\SNIP{SIGA-Paper-Statements:thm:c3-ex-axioms-def-0}{%
\isakeywordONE{thm}\isamarkupfalse%
\ c{\isadigit{3}}{\isacharunderscore}{\kern0pt}ex{\isacharunderscore}{\kern0pt}axioms{\isacharunderscore}{\kern0pt}def%
\isanewline%
}%
\SNIP{SIGA-Paper-Statements:thm:c3-ex-axioms-def-1}{%
\isa{\isaconst{c{\isadigit{3}}{\isacharunderscore}{\kern0pt}ex{\isacharunderscore}{\kern0pt}axioms}\ \isavar{E}\ \isavar{ar}\ \isavar{ante}\ \isavar{kU}\ \isavar{kH}\ {\isasymequiv}\ {\isacharparenleft}{\kern0pt}\isavar{kU}\ {\isasymin}\ \isavar{E}\ {\isasymand}\ \isavar{ar}\ \isavar{kU}\ {\isacharequal}{\kern0pt}\ {\isadigit{1}}\ {\isasymand}\ {\isacharparenleft}{\kern0pt}{\isasymforall}\isabound{d}{\isachardot}{\kern0pt}\ \isavar{ante}\ \isavar{kU}\ {\isacharbrackleft}{\kern0pt}\isabound{d}{\isacharbrackright}{\kern0pt}\ {\isacharequal}{\kern0pt}\ \isaconst{gigc{\isachardot}{\kern0pt}trmApp}\ \isaconst{rga{\isachardot}{\kern0pt}trmTr}\ \isabound{d}{\isacharparenright}{\kern0pt}{\isacharparenright}{\kern0pt}\ {\isasymand}\ \isavar{kH}\ {\isasymin}\ \isavar{E}\ {\isasymand}\ \isavar{ar}\ \isavar{kH}\ {\isacharequal}{\kern0pt}\ {\isadigit{2}}\ {\isasymand}\ {\isacharparenleft}{\kern0pt}{\isasymforall}\isabound{z}\ \isabound{h}{\isachardot}{\kern0pt}\ \isavar{ante}\ \isavar{kH}\ {\isacharbrackleft}{\kern0pt}\isabound{z}{\isacharcomma}{\kern0pt}\ \isabound{h}{\isacharbrackright}{\kern0pt}\ {\isacharequal}{\kern0pt}\ \isaconst{rga{\isachardot}{\kern0pt}HypT}\ \isaconst{rga{\isachardot}{\kern0pt}trmTr}\ \isabound{z}\ \isabound{h}{\isacharparenright}{\kern0pt}}%
}%
\SNIP{SIGA-Paper-Statements:context:c3-exG-0}{%
\isakeywordONE{context}\isamarkupfalse%
\ c{\isadigit{3}}{\isacharunderscore}{\kern0pt}exG%
}%
\SNIP{SIGA-Paper-Statements:thm:c3-ConIGA-0}{%
\isakeywordONE{thm}\isamarkupfalse%
\ c{\isadigit{3}}{\isacharunderscore}{\kern0pt}ConIGA%
\isanewline%
}%
\SNIP{SIGA-Paper-Statements:thm:c3-ConIGA-1}{%
\isa{{\isasymemptyset}\ {\isasymturnstile}\ \isaconst{ConIGA}}%
}%
\SNIP{SIGA-Paper-Statements:context:c3-ex-0}{%
\isakeywordONE{context}\isamarkupfalse%
\ c{\isadigit{3}}{\isacharunderscore}{\kern0pt}ex%
}%
\SNIP{SIGA-Paper-Statements:thm:c3-ConIGA+1-0}{%
\isakeywordONE{thm}\isamarkupfalse%
\ c{\isadigit{3}}{\isacharunderscore}{\kern0pt}ConIGA%
\isanewline%
}%
\SNIP{SIGA-Paper-Statements:thm:c3-ConIGA+1-1}{%
\isa{{\isasymemptyset}\ {\isasymturnstile}\ \isaconst{ConIGA}}%
}%
\SNIP{SIGA-Paper-Statements:context:rga+18-0}{%
\isakeywordONE{context}\isamarkupfalse%
\ rga%
}%
\SNIP{SIGA-Paper-Statements:thm:c3-T-ConIGA-0}{%
\isakeywordONE{thm}\isamarkupfalse%
\ c{\isadigit{3}}{\isacharunderscore}{\kern0pt}T{\isacharunderscore}{\kern0pt}ConIGA%
\isanewline%
}%
\SNIP{SIGA-Paper-Statements:thm:c3-T-ConIGA-1}{%
\isa{\isaconst{prf{\isacharunderscore}{\kern0pt}derives{\isachardot}{\kern0pt}entails}\ {\isacharparenleft}{\kern0pt}\isaconst{sri{\isacharunderscore}{\kern0pt}host{\isachardot}{\kern0pt}sri{\isacharunderscore}{\kern0pt}derives}\ {\isacharbraceleft}{\kern0pt}{\isadigit{1}}{\isadigit{0}}{\isacharcomma}{\kern0pt}\ {\isadigit{1}}{\isadigit{1}}{\isacharbraceright}{\kern0pt}\ \isaconst{c{\isadigit{3}}{\isacharunderscore}{\kern0pt}ar}\ \isaconst{c{\isadigit{3}}{\isacharunderscore}{\kern0pt}ante}\ {\isacharparenleft}{\kern0pt}\isaconst{sri{\isacharunderscore}{\kern0pt}tab{\isachardot}{\kern0pt}sgf{\isacharunderscore}{\kern0pt}gfix}\ {\isacharbraceleft}{\kern0pt}{\isadigit{1}}{\isadigit{0}}{\isacharcomma}{\kern0pt}\ {\isadigit{1}}{\isadigit{1}}{\isacharbraceright}{\kern0pt}\ \isaconst{c{\isadigit{3}}{\isacharunderscore}{\kern0pt}ar}{\isacharparenright}{\kern0pt}\ {\isacharparenleft}{\kern0pt}{\isasymlambda}{\isacharunderscore}{\kern0pt}\ {\isacharunderscore}{\kern0pt}{\isachardot}{\kern0pt}\ {\isacharbrackleft}{\kern0pt}{\isacharbrackright}{\kern0pt}{\isacharparenright}{\kern0pt}{\isacharparenright}{\kern0pt}\ {\isasymemptyset}\ \isaconst{ConIGA}}%
}%
\SNIP{SIGA-Paper-Statements:thm:c3-separation-0}{%
\isakeywordONE{thm}\isamarkupfalse%
\ c{\isadigit{3}}{\isacharunderscore}{\kern0pt}separation%
\isanewline%
}%
\SNIP{SIGA-Paper-Statements:thm:c3-separation-1}{%
\isa{\isaconst{prf{\isacharunderscore}{\kern0pt}derives{\isachardot}{\kern0pt}entails}\ {\isacharparenleft}{\kern0pt}\isaconst{sri{\isacharunderscore}{\kern0pt}host{\isachardot}{\kern0pt}sri{\isacharunderscore}{\kern0pt}derives}\ {\isacharbraceleft}{\kern0pt}{\isadigit{1}}{\isadigit{0}}{\isacharcomma}{\kern0pt}\ {\isadigit{1}}{\isadigit{1}}{\isacharbraceright}{\kern0pt}\ \isaconst{c{\isadigit{3}}{\isacharunderscore}{\kern0pt}ar}\ \isaconst{c{\isadigit{3}}{\isacharunderscore}{\kern0pt}ante}\ {\isacharparenleft}{\kern0pt}\isaconst{sri{\isacharunderscore}{\kern0pt}tab{\isachardot}{\kern0pt}sgf{\isacharunderscore}{\kern0pt}gfix}\ {\isacharbraceleft}{\kern0pt}{\isadigit{1}}{\isadigit{0}}{\isacharcomma}{\kern0pt}\ {\isadigit{1}}{\isadigit{1}}{\isacharbraceright}{\kern0pt}\ \isaconst{c{\isadigit{3}}{\isacharunderscore}{\kern0pt}ar}{\isacharparenright}{\kern0pt}\ {\isacharparenleft}{\kern0pt}{\isasymlambda}{\isacharunderscore}{\kern0pt}\ {\isacharunderscore}{\kern0pt}{\isachardot}{\kern0pt}\ {\isacharbrackleft}{\kern0pt}{\isacharbrackright}{\kern0pt}{\isacharparenright}{\kern0pt}{\isacharparenright}{\kern0pt}\ {\isasymemptyset}\ \isaconst{ConIGA}\ {\isasymand}\ {\isasymnot}\ \isaconst{prf{\isacharunderscore}{\kern0pt}derives{\isachardot}{\kern0pt}entails}\ \isaconst{gi{\isachardot}{\kern0pt}derives}\ {\isasymemptyset}\ \isaconst{ConIGA}\ {\isasymand}\ {\isacharparenleft}{\kern0pt}{\isasymforall}\isabound{{\isasymGamma}}\ \isabound{c}{\isachardot}{\kern0pt}\ \isaconst{prf{\isacharunderscore}{\kern0pt}derives{\isachardot}{\kern0pt}entails}\ \isaconst{gi{\isachardot}{\kern0pt}derives}\ \isabound{{\isasymGamma}}\ \isabound{c}\ {\isasymlongrightarrow}\ \isaconst{prf{\isacharunderscore}{\kern0pt}derives{\isachardot}{\kern0pt}entails}\ {\isacharparenleft}{\kern0pt}\isaconst{sri{\isacharunderscore}{\kern0pt}host{\isachardot}{\kern0pt}sri{\isacharunderscore}{\kern0pt}derives}\ {\isacharbraceleft}{\kern0pt}{\isadigit{1}}{\isadigit{0}}{\isacharcomma}{\kern0pt}\ {\isadigit{1}}{\isadigit{1}}{\isacharbraceright}{\kern0pt}\ \isaconst{c{\isadigit{3}}{\isacharunderscore}{\kern0pt}ar}\ \isaconst{c{\isadigit{3}}{\isacharunderscore}{\kern0pt}ante}\ {\isacharparenleft}{\kern0pt}\isaconst{sri{\isacharunderscore}{\kern0pt}tab{\isachardot}{\kern0pt}sgf{\isacharunderscore}{\kern0pt}gfix}\ {\isacharbraceleft}{\kern0pt}{\isadigit{1}}{\isadigit{0}}{\isacharcomma}{\kern0pt}\ {\isadigit{1}}{\isadigit{1}}{\isacharbraceright}{\kern0pt}\ \isaconst{c{\isadigit{3}}{\isacharunderscore}{\kern0pt}ar}{\isacharparenright}{\kern0pt}\ {\isacharparenleft}{\kern0pt}{\isasymlambda}{\isacharunderscore}{\kern0pt}\ {\isacharunderscore}{\kern0pt}{\isachardot}{\kern0pt}\ {\isacharbrackleft}{\kern0pt}{\isacharbrackright}{\kern0pt}{\isacharparenright}{\kern0pt}{\isacharparenright}{\kern0pt}\ \isabound{{\isasymGamma}}\ \isabound{c}{\isacharparenright}{\kern0pt}}%
}%
\SNIP{SIGA-Paper-Statements:thm:gi-goedel2-ConIGA-0}{%
\isakeywordONE{thm}\isamarkupfalse%
\ gi{\isacharunderscore}{\kern0pt}goedel{\isadigit{2}}{\isacharunderscore}{\kern0pt}ConIGA%
\isanewline%
}%
\SNIP{SIGA-Paper-Statements:thm:gi-goedel2-ConIGA-1}{%
\isa{{\isasymnot}\ \isaconst{prf{\isacharunderscore}{\kern0pt}derives{\isachardot}{\kern0pt}entails}\ \isaconst{gi{\isachardot}{\kern0pt}derives}\ {\isasymemptyset}\ \isaconst{ConIGA}}%
}%
\SNIP{SIGA-Paper-Statements:thm:c3-sound-0}{%
\isakeywordONE{thm}\isamarkupfalse%
\ c{\isadigit{3}}{\isacharunderscore}{\kern0pt}sound%
\isanewline%
}%
\SNIP{SIGA-Paper-Statements:thm:c3-sound-1}{%
\isa{\isaconst{sri{\isacharunderscore}{\kern0pt}sound}\ \isaconst{sri{\isacharunderscore}{\kern0pt}nlt}\ \isaconst{sri{\isacharunderscore}{\kern0pt}nR}\ {\isacharbraceleft}{\kern0pt}{\isadigit{1}}{\isadigit{0}}{\isacharcomma}{\kern0pt}\ {\isadigit{1}}{\isadigit{1}}{\isacharbraceright}{\kern0pt}\ \isaconst{c{\isadigit{3}}{\isacharunderscore}{\kern0pt}ar}\ {\isacharparenleft}{\kern0pt}{\isasymlambda}{\isacharunderscore}{\kern0pt}{\isachardot}{\kern0pt}\ {\isadigit{0}}{\isacharparenright}{\kern0pt}\ \isaconst{c{\isadigit{3}}{\isacharunderscore}{\kern0pt}ante}\ {\isacharparenleft}{\kern0pt}\isaconst{sri{\isacharunderscore}{\kern0pt}tab{\isachardot}{\kern0pt}sgf{\isacharunderscore}{\kern0pt}gfix}\ {\isacharbraceleft}{\kern0pt}{\isadigit{1}}{\isadigit{0}}{\isacharcomma}{\kern0pt}\ {\isadigit{1}}{\isadigit{1}}{\isacharbraceright}{\kern0pt}\ \isaconst{c{\isadigit{3}}{\isacharunderscore}{\kern0pt}ar}{\isacharparenright}{\kern0pt}}%
}%
\SNIP{SIGA-Paper-Statements:thm:c3-consistent-0}{%
\isakeywordONE{thm}\isamarkupfalse%
\ c{\isadigit{3}}{\isacharunderscore}{\kern0pt}consistent%
\isanewline%
}%
\SNIP{SIGA-Paper-Statements:thm:c3-consistent-1}{%
\isa{{\isasymnot}\ \isaconst{prf{\isacharunderscore}{\kern0pt}derives{\isachardot}{\kern0pt}entails}\ {\isacharparenleft}{\kern0pt}\isaconst{sri{\isacharunderscore}{\kern0pt}host{\isachardot}{\kern0pt}sri{\isacharunderscore}{\kern0pt}derives}\ {\isacharbraceleft}{\kern0pt}{\isadigit{1}}{\isadigit{0}}{\isacharcomma}{\kern0pt}\ {\isadigit{1}}{\isadigit{1}}{\isacharbraceright}{\kern0pt}\ \isaconst{c{\isadigit{3}}{\isacharunderscore}{\kern0pt}ar}\ \isaconst{c{\isadigit{3}}{\isacharunderscore}{\kern0pt}ante}\ {\isacharparenleft}{\kern0pt}\isaconst{sri{\isacharunderscore}{\kern0pt}tab{\isachardot}{\kern0pt}sgf{\isacharunderscore}{\kern0pt}gfix}\ {\isacharbraceleft}{\kern0pt}{\isadigit{1}}{\isadigit{0}}{\isacharcomma}{\kern0pt}\ {\isadigit{1}}{\isadigit{1}}{\isacharbraceright}{\kern0pt}\ \isaconst{c{\isadigit{3}}{\isacharunderscore}{\kern0pt}ar}{\isacharparenright}{\kern0pt}\ {\isacharparenleft}{\kern0pt}{\isasymlambda}{\isacharunderscore}{\kern0pt}\ {\isacharunderscore}{\kern0pt}{\isachardot}{\kern0pt}\ {\isacharbrackleft}{\kern0pt}{\isacharbrackright}{\kern0pt}{\isacharparenright}{\kern0pt}{\isacharparenright}{\kern0pt}\ {\isasymemptyset}\ {\isacharparenleft}{\kern0pt}\isactrlbold {\isadigit{0}}\ \isactrlbold {\isacharequal}{\kern0pt}\ \isactrlbold n{\isadigit{1}}{\isacharparenright}{\kern0pt}}%
}%
\SNIP{SIGA-Paper-Statements:thm:c3-IGA-consistent-via-ConIGA-0}{%
\isakeywordONE{thm}\isamarkupfalse%
\ c{\isadigit{3}}{\isacharunderscore}{\kern0pt}IGA{\isacharunderscore}{\kern0pt}consistent{\isacharunderscore}{\kern0pt}via{\isacharunderscore}{\kern0pt}ConIGA%
\isanewline%
}%
\SNIP{SIGA-Paper-Statements:thm:c3-IGA-consistent-via-ConIGA-1}{%
\isa{{\isasymnot}\ \isaconst{prf{\isacharunderscore}{\kern0pt}derives{\isachardot}{\kern0pt}entails}\ \isaconst{gi{\isachardot}{\kern0pt}derives}\ {\isasymemptyset}\ {\isacharparenleft}{\kern0pt}\isactrlbold {\isadigit{0}}\ \isactrlbold {\isacharequal}{\kern0pt}\ \isactrlbold n\isaconst{Suc}\ {\isadigit{0}}{\isacharparenright}{\kern0pt}}%
}%
\SNIP{SIGA-Paper-Statements:thm:g2t-def-0}{%
\isakeywordONE{thm}\isamarkupfalse%
\ g{\isadigit{2}}t{\isacharunderscore}{\kern0pt}def%
\isanewline%
}%
\SNIP{SIGA-Paper-Statements:thm:g2t-def-1}{%
\isa{\isaconst{g{\isadigit{2}}t}\ \isavar{L}\ \isavar{D}\ \isavar{ent}\ {\isasymequiv}\ {\isacharparenleft}{\kern0pt}{\isacharparenleft}{\kern0pt}{\isasymforall}\isabound{P}\ \isabound{{\isasymGamma}}\ \isabound{c}{\isachardot}{\kern0pt}\ {\isacharparenleft}{\kern0pt}\isaconst{pr{\isadigit{2}}fi}\ {\isacharparenleft}{\kern0pt}\isaconst{rga{\isachardot}{\kern0pt}drvChkIdxG}\ \isavar{L}{\isacharparenright}{\kern0pt}\ {\isasymlangle}{\isasymlbrace}\isabound{P}{\isasymrbrace}{\isacharcomma}{\kern0pt}{\isasymlbrace}\isabound{{\isasymGamma}}{\isasymrbrace}{\isasymrangle}\ {\isasymlbrace}\isabound{c}{\isasymrbrace}\ {\isasymnoteq}\ {\isadigit{0}}{\isacharparenright}{\kern0pt}\ {\isacharequal}{\kern0pt}\ \isavar{D}\ \isabound{P}\ \isabound{{\isasymGamma}}\ \isabound{c}{\isacharparenright}{\kern0pt}\ {\isasymand}\ \isaconst{rga{\isachardot}{\kern0pt}tblShift}\ {\isacharparenleft}{\kern0pt}\isaconst{rga{\isachardot}{\kern0pt}drvChkIdxG}\ \isavar{L}{\isacharparenright}{\kern0pt}{\isacharparenright}{\kern0pt}\ {\isasymand}\ \isaconst{set}\ \isaconst{rga{\isachardot}{\kern0pt}drvChkList}\ {\isasymsubseteq}\ \isaconst{set}\ \isavar{L}\ {\isasymand}\ \isaconst{gcalc{\isacharunderscore}{\kern0pt}strip}\ \isavar{ent}\ {\isasymand}\ {\isacharparenleft}{\kern0pt}{\isasymforall}\isabound{{\isasymGamma}}\ \isabound{c}{\isachardot}{\kern0pt}\ \isavar{ent}\ \isabound{{\isasymGamma}}\ \isabound{c}\ {\isasymlongrightarrow}\ {\isacharparenleft}{\kern0pt}{\isasymexists}\isabound{Q}{\isachardot}{\kern0pt}\ \isaconst{prf{\isacharunderscore}{\kern0pt}derives{\isachardot}{\kern0pt}proves}\ \isavar{D}\ \isabound{Q}\ \isabound{{\isasymGamma}}\ \isabound{c}{\isacharparenright}{\kern0pt}{\isacharparenright}{\kern0pt}}%
}%
\SNIP{SIGA-Paper-Statements:context:g2t-0}{%
\isakeywordONE{context}\isamarkupfalse%
\ g{\isadigit{2}}t%
}%
\SNIP{SIGA-Paper-Statements:thm:hg2-goedel2-0}{%
\isakeywordONE{thm}\isamarkupfalse%
\ hg{\isadigit{2}}{\isacharunderscore}{\kern0pt}goedel{\isadigit{2}}%
\isanewline%
}%
\SNIP{SIGA-Paper-Statements:thm:hg2-goedel2-1}{%
\isa{{\isasymnot}\ \isafree{ent}\ {\isasymemptyset}\ {\isacharparenleft}{\kern0pt}\isactrlbold {\isadigit{0}}\ \isactrlbold {\isacharequal}{\kern0pt}\ \isactrlbold n{\isadigit{1}}{\isacharparenright}{\kern0pt}\ {\isasymLongrightarrow}\ {\isasymnot}\ \isafree{ent}\ {\isasymemptyset}\ {\isacharparenleft}{\kern0pt}\isactrlbold A\ \isactrlbold {\isasymcdot}\ {\isacharparenleft}{\kern0pt}\isactrlbold {\isasymlambda}{\isacharparenleft}{\kern0pt}\isactrlbold {\isasymnot}\isaconst{hChk}\ \isactrlbold v\isactrlsub {\isadigit{0}}\ \isaconst{cEq{\isadigit{0}}{\isadigit{1}}}{\isacharparenright}{\kern0pt}{\isacharparenright}{\kern0pt}{\isacharparenright}{\kern0pt}}%
}%
\SNIP{SIGA-Paper-Statements:context:sri-tab-re+1-0}{%
\isakeywordONE{context}\isamarkupfalse%
\ sri{\isacharunderscore}{\kern0pt}tab{\isacharunderscore}{\kern0pt}re%
}%
\SNIP{SIGA-Paper-Statements:thm:hg2-goedel2-fin-0}{%
\isakeywordONE{thm}\isamarkupfalse%
\ hg{\isadigit{2}}{\isacharunderscore}{\kern0pt}goedel{\isadigit{2}}{\isacharunderscore}{\kern0pt}fin%
\isanewline%
}%
\SNIP{SIGA-Paper-Statements:thm:hg2-goedel2-fin-1}{%
\isa{{\isasymlbrakk}\isaconst{set}\ \isavar{ks}\ {\isacharequal}{\kern0pt}\ \isafree{E}{\isacharsemicolon}{\kern0pt}\ \isaconst{sri{\isacharunderscore}{\kern0pt}ordv}\ \isafree{slt}\ \isafree{sR}{\isasymrbrakk}\ {\isasymLongrightarrow}\ {\isasymnot}\ \isaconst{prf{\isacharunderscore}{\kern0pt}derives{\isachardot}{\kern0pt}entails}\ {\isacharparenleft}{\kern0pt}\isaconst{sri{\isacharunderscore}{\kern0pt}host{\isachardot}{\kern0pt}sri{\isacharunderscore}{\kern0pt}derives}\ \isafree{E}\ \isafree{ar}\ \isafree{ante}\ \isaconst{sgf{\isacharunderscore}{\kern0pt}gfix}\ {\isacharparenleft}{\kern0pt}{\isasymlambda}{\isacharunderscore}{\kern0pt}\ {\isacharunderscore}{\kern0pt}{\isachardot}{\kern0pt}\ {\isacharbrackleft}{\kern0pt}{\isacharbrackright}{\kern0pt}{\isacharparenright}{\kern0pt}{\isacharparenright}{\kern0pt}\ {\isasymemptyset}\ {\isacharparenleft}{\kern0pt}\isactrlbold A\ \isactrlbold {\isasymcdot}\ {\isacharparenleft}{\kern0pt}\isactrlbold {\isasymlambda}{\isacharparenleft}{\kern0pt}\isactrlbold {\isasymnot}\isaconst{iChkD}\ {\isacharparenleft}{\kern0pt}\isaconst{drvChkIdxG}\ {\isacharparenleft}{\kern0pt}\isaconst{hostL}\ {\isacharparenleft}{\kern0pt}\isaconst{finMemIdx}\ \isavar{ks}{\isacharparenright}{\kern0pt}\ {\isacharparenleft}{\kern0pt}\isaconst{finTabIdx}\ \isavar{ks}\ \isafree{ar}{\isacharparenright}{\kern0pt}\ {\isacharparenleft}{\kern0pt}\isaconst{finTabIdx}\ \isavar{ks}\ {\isacharparenleft}{\kern0pt}{\isasymlambda}\isabound{k}{\isachardot}{\kern0pt}\ {\isasymlbrace}\isafree{ante}\ \isabound{k}\ {\isacharparenleft}{\kern0pt}\isaconst{map}\ \isaconst{trmVar}\ {\isacharbrackleft}{\kern0pt}{\isadigit{0}}{\isachardot}{\kern0pt}{\isachardot}{\kern0pt}{\isacharless}{\kern0pt}\isafree{ar}\ \isabound{k}{\isacharbrackright}{\kern0pt}{\isacharparenright}{\kern0pt}{\isasymrbrace}{\isacharparenright}{\kern0pt}{\isacharparenright}{\kern0pt}\ {\isacharparenleft}{\kern0pt}\isaconst{hostLx}\ {\isacharparenleft}{\kern0pt}\isaconst{finMemIdx}\ \isavar{ks}{\isacharparenright}{\kern0pt}\ {\isacharparenleft}{\kern0pt}\isaconst{chkGfixXIdx}\ {\isacharparenleft}{\kern0pt}\isaconst{miG}\ {\isacharparenleft}{\kern0pt}\isaconst{finMemIdx}\ \isavar{ks}{\isacharparenright}{\kern0pt}{\isacharparenright}{\kern0pt}\ {\isacharparenleft}{\kern0pt}\isaconst{finTabIdx}\ \isavar{ks}\ \isafree{ar}{\isacharparenright}{\kern0pt}\ {\isacharparenleft}{\kern0pt}\isaconst{wftXdIdx}\ {\isacharparenleft}{\kern0pt}\isaconst{miG}\ {\isacharparenleft}{\kern0pt}\isaconst{finMemIdx}\ \isavar{ks}{\isacharparenright}{\kern0pt}{\isacharparenright}{\kern0pt}{\isacharparenright}{\kern0pt}{\isacharparenright}{\kern0pt}{\isacharparenright}{\kern0pt}{\isacharparenright}{\kern0pt}{\isacharparenright}{\kern0pt}\ \isactrlbold v\isactrlsub {\isadigit{0}}\ \isaconst{cEq{\isadigit{0}}{\isadigit{1}}}{\isacharparenright}{\kern0pt}{\isacharparenright}{\kern0pt}{\isacharparenright}{\kern0pt}}%
}%
\SNIP{SIGA-Paper-Statements:thm:c3x-hostLg-faithful-fin-0}{%
\isakeywordONE{thm}\isamarkupfalse%
\ c{\isadigit{3}}x{\isacharunderscore}{\kern0pt}hostLg{\isacharunderscore}{\kern0pt}faithful{\isacharunderscore}{\kern0pt}fin%
\isanewline%
}%
\SNIP{SIGA-Paper-Statements:thm:c3x-hostLg-faithful-fin-1}{%
\isa{\isaconst{set}\ \isavar{ks}\ {\isacharequal}{\kern0pt}\ \isafree{E}\ {\isasymLongrightarrow}\ {\isacharparenleft}{\kern0pt}{\isasymemptyset}\ {\isasymturnstile}\ \isaconst{iChkD}\ {\isacharparenleft}{\kern0pt}\isaconst{drvChkIdxG}\ {\isacharparenleft}{\kern0pt}\isaconst{hostL}\ {\isacharparenleft}{\kern0pt}\isaconst{finMemIdx}\ \isavar{ks}{\isacharparenright}{\kern0pt}\ {\isacharparenleft}{\kern0pt}\isaconst{finTabIdx}\ \isavar{ks}\ \isafree{ar}{\isacharparenright}{\kern0pt}\ {\isacharparenleft}{\kern0pt}\isaconst{finTabIdx}\ \isavar{ks}\ {\isacharparenleft}{\kern0pt}{\isasymlambda}\isabound{k}{\isachardot}{\kern0pt}\ {\isasymlbrace}\isafree{ante}\ \isabound{k}\ {\isacharparenleft}{\kern0pt}\isaconst{map}\ \isaconst{trmVar}\ {\isacharbrackleft}{\kern0pt}{\isadigit{0}}{\isachardot}{\kern0pt}{\isachardot}{\kern0pt}{\isacharless}{\kern0pt}\isafree{ar}\ \isabound{k}{\isacharbrackright}{\kern0pt}{\isacharparenright}{\kern0pt}{\isasymrbrace}{\isacharparenright}{\kern0pt}{\isacharparenright}{\kern0pt}\ {\isacharparenleft}{\kern0pt}\isaconst{hostLx}\ {\isacharparenleft}{\kern0pt}\isaconst{finMemIdx}\ \isavar{ks}{\isacharparenright}{\kern0pt}\ {\isacharparenleft}{\kern0pt}\isaconst{chkGfixXIdx}\ {\isacharparenleft}{\kern0pt}\isaconst{miG}\ {\isacharparenleft}{\kern0pt}\isaconst{finMemIdx}\ \isavar{ks}{\isacharparenright}{\kern0pt}{\isacharparenright}{\kern0pt}\ {\isacharparenleft}{\kern0pt}\isaconst{finTabIdx}\ \isavar{ks}\ \isafree{ar}{\isacharparenright}{\kern0pt}\ {\isacharparenleft}{\kern0pt}\isaconst{wftXdIdx}\ {\isacharparenleft}{\kern0pt}\isaconst{miG}\ {\isacharparenleft}{\kern0pt}\isaconst{finMemIdx}\ \isavar{ks}{\isacharparenright}{\kern0pt}{\isacharparenright}{\kern0pt}{\isacharparenright}{\kern0pt}{\isacharparenright}{\kern0pt}{\isacharparenright}{\kern0pt}{\isacharparenright}{\kern0pt}{\isacharparenright}{\kern0pt}\ {\isacharparenleft}{\kern0pt}\isactrlbold n{\isasymlbrace}\isavar{P}{\isasymrbrace}{\isacharparenright}{\kern0pt}\ {\isacharparenleft}{\kern0pt}\isactrlbold n{\isasymlbrace}\isavar{c}{\isasymrbrace}{\isacharparenright}{\kern0pt}{\isacharparenright}{\kern0pt}\ {\isacharequal}{\kern0pt}\ \isaconst{prf{\isacharunderscore}{\kern0pt}derives{\isachardot}{\kern0pt}proves}\ {\isacharparenleft}{\kern0pt}\isaconst{sri{\isacharunderscore}{\kern0pt}host{\isachardot}{\kern0pt}sri{\isacharunderscore}{\kern0pt}derives}\ \isafree{E}\ \isafree{ar}\ \isafree{ante}\ \isaconst{sgf{\isacharunderscore}{\kern0pt}gfix}\ {\isacharparenleft}{\kern0pt}{\isasymlambda}{\isacharunderscore}{\kern0pt}\ {\isacharunderscore}{\kern0pt}{\isachardot}{\kern0pt}\ {\isacharbrackleft}{\kern0pt}{\isacharbrackright}{\kern0pt}{\isacharparenright}{\kern0pt}{\isacharparenright}{\kern0pt}\ \isavar{P}\ {\isasymemptyset}\ \isavar{c}}%
}%
\SNIP{SIGA-Paper-Statements:context:rga+19-0}{%
\isakeywordONE{context}\isamarkupfalse%
\ rga%
}%
\SNIP{SIGA-Paper-Statements:thm:c3xPhi-def-0}{%
\isakeywordONE{thm}\isamarkupfalse%
\ c{\isadigit{3}}xPhi{\isacharunderscore}{\kern0pt}def%
\isanewline%
}%
\SNIP{SIGA-Paper-Statements:thm:c3xPhi-def-1}{%
\isa{\isaconst{c{\isadigit{3}}xPhi}\ \isavar{sps}\ {\isasymequiv}\ \isaconst{disjL}\ {\isacharparenleft}{\kern0pt}\isaconst{trClauses}\ {\isacharat}{\kern0pt}\ \isaconst{c{\isadigit{3}}xExt}\ \isavar{sps}{\isacharparenright}{\kern0pt}}%
}%
\SNIP{SIGA-Paper-Statements:thm:c3xTr-def-0}{%
\isakeywordONE{thm}\isamarkupfalse%
\ c{\isadigit{3}}xTr{\isacharunderscore}{\kern0pt}def%
\isanewline%
}%
\SNIP{SIGA-Paper-Statements:thm:c3xTr-def-1}{%
\isa{\isaconst{c{\isadigit{3}}xTr}\ \isavar{sps}\ {\isasymequiv}\ \isaconst{trmGfix}\ {\isacharparenleft}{\kern0pt}\isaconst{c{\isadigit{3}}xPhi}\ \isavar{sps}{\isacharparenright}{\kern0pt}}%
}%
\SNIP{SIGA-Paper-Statements:thm:stwS-0}{%
\isakeywordONE{thm}\isamarkupfalse%
\ stwS{\isachardot}{\kern0pt}simps%
\isanewline%
}%
\SNIP{SIGA-Paper-Statements:thm:stwS-1}{%
\isa{\isaconst{stwS}\ {\isadigit{0}}\ {\isacharequal}{\kern0pt}\ {\isacharbrackleft}{\kern0pt}{\isacharbrackright}{\kern0pt}\isasep\isanewline
}%
\SNIP{SIGA-Paper-Statements:thm:stwS-2}{%
\isaconst{stwS}\ {\isacharparenleft}{\kern0pt}\isaconst{Suc}\ \isavar{n}{\isacharparenright}{\kern0pt}\ {\isacharequal}{\kern0pt}\ \isaconst{stwS}\ \isavar{n}\ {\isacharat}{\kern0pt}\ \isaconst{c{\isadigit{3}}x{\isacharunderscore}{\kern0pt}spT}\ {\isacharparenleft}{\kern0pt}\isaconst{c{\isadigit{3}}xTr}\ {\isacharparenleft}{\kern0pt}\isaconst{stwS}\ \isavar{n}{\isacharparenright}{\kern0pt}{\isacharparenright}{\kern0pt}\ {\isacharparenleft}{\kern0pt}{\isadigit{1}}{\isadigit{0}}\ {\isacharplus}{\kern0pt}\ {\isadigit{2}}\ {\isacharasterisk}{\kern0pt}\ \isavar{n}{\isacharparenright}{\kern0pt}\ {\isacharparenleft}{\kern0pt}{\isadigit{1}}{\isadigit{1}}\ {\isacharplus}{\kern0pt}\ {\isadigit{2}}\ {\isacharasterisk}{\kern0pt}\ \isavar{n}{\isacharparenright}{\kern0pt}}%
}%
\SNIP{SIGA-Paper-Statements:thm:stwT-def-0}{%
\isakeywordONE{thm}\isamarkupfalse%
\ stwT{\isacharunderscore}{\kern0pt}def%
\isanewline%
}%
\SNIP{SIGA-Paper-Statements:thm:stwT-def-1}{%
\isa{\isaconst{stwT}\ \isavar{j}\ {\isasymequiv}\ \isaconst{c{\isadigit{3}}xTr}\ {\isacharparenleft}{\kern0pt}\isaconst{stwS}\ \isavar{j}{\isacharparenright}{\kern0pt}}%
}%
\SNIP{SIGA-Paper-Statements:thm:stwE-def-0}{%
\isakeywordONE{thm}\isamarkupfalse%
\ stwE{\isacharunderscore}{\kern0pt}def%
\isanewline%
}%
\SNIP{SIGA-Paper-Statements:thm:stwE-def-1}{%
\isa{\isaconst{stwE}\ \isavar{n}\ {\isasymequiv}\ {\isacharbraceleft}{\kern0pt}{\isadigit{1}}{\isadigit{0}}{\isachardot}{\kern0pt}{\isachardot}{\kern0pt}{\isacharless}{\kern0pt}{\isadigit{1}}{\isadigit{2}}\ {\isacharplus}{\kern0pt}\ {\isadigit{2}}\ {\isacharasterisk}{\kern0pt}\ \isavar{n}{\isacharbraceright}{\kern0pt}}%
}%
\SNIP{SIGA-Paper-Statements:thm:stwAr-def-0}{%
\isakeywordONE{thm}\isamarkupfalse%
\ stwAr{\isacharunderscore}{\kern0pt}def%
\isanewline%
}%
\SNIP{SIGA-Paper-Statements:thm:stwAr-def-1}{%
\isa{\isaconst{stwAr}\ \isavar{k}\ {\isasymequiv}\ if\ \isaconst{even}\ \isavar{k}\ then\ {\isadigit{1}}\ else\ {\isadigit{2}}}%
}%
\SNIP{SIGA-Paper-Statements:thm:stwLv-def-0}{%
\isakeywordONE{thm}\isamarkupfalse%
\ stwLv{\isacharunderscore}{\kern0pt}def%
\isanewline%
}%
\SNIP{SIGA-Paper-Statements:thm:stwLv-def-1}{%
\isa{\isaconst{stwLv}\ \isavar{k}\ {\isasymequiv}\ {\isacharparenleft}{\kern0pt}\isavar{k}\ {\isacharminus}{\kern0pt}\ {\isadigit{1}}{\isadigit{0}}{\isacharparenright}{\kern0pt}\ div\ {\isadigit{2}}}%
}%
\SNIP{SIGA-Paper-Statements:thm:stwAnte-def-0}{%
\isakeywordONE{thm}\isamarkupfalse%
\ stwAnte{\isacharunderscore}{\kern0pt}def%
\isanewline%
}%
\SNIP{SIGA-Paper-Statements:thm:stwAnte-def-1}{%
\isa{\isaconst{stwAnte}\ \isavar{k}\ \isavar{ts}\ {\isasymequiv}\ if\ \isaconst{even}\ \isavar{k}\ then\ \isaconst{stwT}\ {\isacharparenleft}{\kern0pt}\isaconst{stwLv}\ \isavar{k}{\isacharparenright}{\kern0pt}\ \isactrlbold {\isasymcdot}\ \isaconst{hd}\ \isavar{ts}\ else\ \isaconst{HypT}\ {\isacharparenleft}{\kern0pt}\isaconst{stwT}\ {\isacharparenleft}{\kern0pt}\isaconst{stwLv}\ \isavar{k}{\isacharparenright}{\kern0pt}{\isacharparenright}{\kern0pt}\ {\isacharparenleft}{\kern0pt}\isaconst{hd}\ \isavar{ts}{\isacharparenright}{\kern0pt}\ {\isacharparenleft}{\kern0pt}\isaconst{hd}\ {\isacharparenleft}{\kern0pt}\isaconst{tl}\ \isavar{ts}{\isacharparenright}{\kern0pt}{\isacharparenright}{\kern0pt}}%
}%
\SNIP{SIGA-Paper-Statements:thm:stw-T-0-0}{%
\isakeywordONE{thm}\isamarkupfalse%
\ stw{\isacharunderscore}{\kern0pt}T{\isacharunderscore}{\kern0pt}{\isadigit{0}}%
\isanewline%
}%
\SNIP{SIGA-Paper-Statements:thm:stw-T-0-1}{%
\isa{\isaconst{stwT}\ {\isadigit{0}}\ {\isacharequal}{\kern0pt}\ \isaconst{trmTr}}%
}%
\SNIP{SIGA-Paper-Statements:thm:stw-step-0}{%
\isakeywordONE{thm}\isamarkupfalse%
\ stw{\isacharunderscore}{\kern0pt}step%
\isanewline%
}%
\SNIP{SIGA-Paper-Statements:thm:stw-step-1}{%
\isa{\isaconst{prf{\isacharunderscore}{\kern0pt}derives{\isachardot}{\kern0pt}entails}\ {\isacharparenleft}{\kern0pt}\isaconst{sri{\isacharunderscore}{\kern0pt}host{\isachardot}{\kern0pt}sri{\isacharunderscore}{\kern0pt}derives}\ {\isacharparenleft}{\kern0pt}\isaconst{stwE}\ {\isacharparenleft}{\kern0pt}\isaconst{Suc}\ \isavar{n}{\isacharparenright}{\kern0pt}{\isacharparenright}{\kern0pt}\ \isaconst{stwAr}\ \isaconst{stwAnte}\ {\isacharparenleft}{\kern0pt}\isaconst{sri{\isacharunderscore}{\kern0pt}tab{\isachardot}{\kern0pt}sgf{\isacharunderscore}{\kern0pt}gfix}\ {\isacharparenleft}{\kern0pt}\isaconst{stwE}\ {\isacharparenleft}{\kern0pt}\isaconst{Suc}\ \isavar{n}{\isacharparenright}{\kern0pt}{\isacharparenright}{\kern0pt}\ \isaconst{stwAr}{\isacharparenright}{\kern0pt}\ {\isacharparenleft}{\kern0pt}{\isasymlambda}{\isacharunderscore}{\kern0pt}\ {\isacharunderscore}{\kern0pt}{\isachardot}{\kern0pt}\ {\isacharbrackleft}{\kern0pt}{\isacharbrackright}{\kern0pt}{\isacharparenright}{\kern0pt}{\isacharparenright}{\kern0pt}\ {\isasymemptyset}\ {\isacharparenleft}{\kern0pt}\isactrlbold A\ \isactrlbold {\isasymcdot}\ {\isacharparenleft}{\kern0pt}\isactrlbold {\isasymlambda}{\isacharparenleft}{\kern0pt}\isactrlbold {\isasymnot}\isaconst{iChkD}\ {\isacharparenleft}{\kern0pt}\isaconst{drvChkIdxG}\ {\isacharparenleft}{\kern0pt}\isaconst{hostL}\ {\isacharparenleft}{\kern0pt}\isaconst{finMemIdx}\ {\isacharbrackleft}{\kern0pt}{\isadigit{1}}{\isadigit{0}}{\isachardot}{\kern0pt}{\isachardot}{\kern0pt}{\isacharless}{\kern0pt}{\isadigit{1}}{\isadigit{2}}\ {\isacharplus}{\kern0pt}\ {\isadigit{2}}\ {\isacharasterisk}{\kern0pt}\ \isavar{n}{\isacharbrackright}{\kern0pt}{\isacharparenright}{\kern0pt}\ {\isacharparenleft}{\kern0pt}\isaconst{finTabIdx}\ {\isacharbrackleft}{\kern0pt}{\isadigit{1}}{\isadigit{0}}{\isachardot}{\kern0pt}{\isachardot}{\kern0pt}{\isacharless}{\kern0pt}{\isadigit{1}}{\isadigit{2}}\ {\isacharplus}{\kern0pt}\ {\isadigit{2}}\ {\isacharasterisk}{\kern0pt}\ \isavar{n}{\isacharbrackright}{\kern0pt}\ \isaconst{stwAr}{\isacharparenright}{\kern0pt}\ {\isacharparenleft}{\kern0pt}\isaconst{finTabIdx}\ {\isacharbrackleft}{\kern0pt}{\isadigit{1}}{\isadigit{0}}{\isachardot}{\kern0pt}{\isachardot}{\kern0pt}{\isacharless}{\kern0pt}{\isadigit{1}}{\isadigit{2}}\ {\isacharplus}{\kern0pt}\ {\isadigit{2}}\ {\isacharasterisk}{\kern0pt}\ \isavar{n}{\isacharbrackright}{\kern0pt}\ {\isacharparenleft}{\kern0pt}{\isasymlambda}\isabound{k}{\isachardot}{\kern0pt}\ {\isasymlbrace}\isaconst{stwAnte}\ \isabound{k}\ {\isacharparenleft}{\kern0pt}\isaconst{map}\ \isaconst{trmVar}\ {\isacharbrackleft}{\kern0pt}{\isadigit{0}}{\isachardot}{\kern0pt}{\isachardot}{\kern0pt}{\isacharless}{\kern0pt}\isaconst{stwAr}\ \isabound{k}{\isacharbrackright}{\kern0pt}{\isacharparenright}{\kern0pt}{\isasymrbrace}{\isacharparenright}{\kern0pt}{\isacharparenright}{\kern0pt}\ {\isacharparenleft}{\kern0pt}\isaconst{hostLx}\ {\isacharparenleft}{\kern0pt}\isaconst{finMemIdx}\ {\isacharbrackleft}{\kern0pt}{\isadigit{1}}{\isadigit{0}}{\isachardot}{\kern0pt}{\isachardot}{\kern0pt}{\isacharless}{\kern0pt}{\isadigit{1}}{\isadigit{2}}\ {\isacharplus}{\kern0pt}\ {\isadigit{2}}\ {\isacharasterisk}{\kern0pt}\ \isavar{n}{\isacharbrackright}{\kern0pt}{\isacharparenright}{\kern0pt}\ {\isacharparenleft}{\kern0pt}\isaconst{chkGfixXIdx}\ {\isacharparenleft}{\kern0pt}\isaconst{miG}\ {\isacharparenleft}{\kern0pt}\isaconst{finMemIdx}\ {\isacharbrackleft}{\kern0pt}{\isadigit{1}}{\isadigit{0}}{\isachardot}{\kern0pt}{\isachardot}{\kern0pt}{\isacharless}{\kern0pt}{\isadigit{1}}{\isadigit{2}}\ {\isacharplus}{\kern0pt}\ {\isadigit{2}}\ {\isacharasterisk}{\kern0pt}\ \isavar{n}{\isacharbrackright}{\kern0pt}{\isacharparenright}{\kern0pt}{\isacharparenright}{\kern0pt}\ {\isacharparenleft}{\kern0pt}\isaconst{finTabIdx}\ {\isacharbrackleft}{\kern0pt}{\isadigit{1}}{\isadigit{0}}{\isachardot}{\kern0pt}{\isachardot}{\kern0pt}{\isacharless}{\kern0pt}{\isadigit{1}}{\isadigit{2}}\ {\isacharplus}{\kern0pt}\ {\isadigit{2}}\ {\isacharasterisk}{\kern0pt}\ \isavar{n}{\isacharbrackright}{\kern0pt}\ \isaconst{stwAr}{\isacharparenright}{\kern0pt}\ {\isacharparenleft}{\kern0pt}\isaconst{wftXdIdx}\ {\isacharparenleft}{\kern0pt}\isaconst{miG}\ {\isacharparenleft}{\kern0pt}\isaconst{finMemIdx}\ {\isacharbrackleft}{\kern0pt}{\isadigit{1}}{\isadigit{0}}{\isachardot}{\kern0pt}{\isachardot}{\kern0pt}{\isacharless}{\kern0pt}{\isadigit{1}}{\isadigit{2}}\ {\isacharplus}{\kern0pt}\ {\isadigit{2}}\ {\isacharasterisk}{\kern0pt}\ \isavar{n}{\isacharbrackright}{\kern0pt}{\isacharparenright}{\kern0pt}{\isacharparenright}{\kern0pt}{\isacharparenright}{\kern0pt}{\isacharparenright}{\kern0pt}{\isacharparenright}{\kern0pt}{\isacharparenright}{\kern0pt}{\isacharparenright}{\kern0pt}\ \isactrlbold v\isactrlsub {\isadigit{0}}\ \isaconst{cEq{\isadigit{0}}{\isadigit{1}}}{\isacharparenright}{\kern0pt}{\isacharparenright}{\kern0pt}{\isacharparenright}{\kern0pt}}%
}%
\SNIP{SIGA-Paper-Statements:thm:stw-faithful-0}{%
\isakeywordONE{thm}\isamarkupfalse%
\ stw{\isacharunderscore}{\kern0pt}faithful%
\isanewline%
}%
\SNIP{SIGA-Paper-Statements:thm:stw-faithful-1}{%
\isa{{\isacharparenleft}{\kern0pt}{\isasymemptyset}\ {\isasymturnstile}\ \isaconst{iChkD}\ {\isacharparenleft}{\kern0pt}\isaconst{drvChkIdxG}\ {\isacharparenleft}{\kern0pt}\isaconst{hostL}\ {\isacharparenleft}{\kern0pt}\isaconst{finMemIdx}\ {\isacharbrackleft}{\kern0pt}{\isadigit{1}}{\isadigit{0}}{\isachardot}{\kern0pt}{\isachardot}{\kern0pt}{\isacharless}{\kern0pt}{\isadigit{1}}{\isadigit{2}}\ {\isacharplus}{\kern0pt}\ {\isadigit{2}}\ {\isacharasterisk}{\kern0pt}\ \isavar{n}{\isacharbrackright}{\kern0pt}{\isacharparenright}{\kern0pt}\ {\isacharparenleft}{\kern0pt}\isaconst{finTabIdx}\ {\isacharbrackleft}{\kern0pt}{\isadigit{1}}{\isadigit{0}}{\isachardot}{\kern0pt}{\isachardot}{\kern0pt}{\isacharless}{\kern0pt}{\isadigit{1}}{\isadigit{2}}\ {\isacharplus}{\kern0pt}\ {\isadigit{2}}\ {\isacharasterisk}{\kern0pt}\ \isavar{n}{\isacharbrackright}{\kern0pt}\ \isaconst{stwAr}{\isacharparenright}{\kern0pt}\ {\isacharparenleft}{\kern0pt}\isaconst{finTabIdx}\ {\isacharbrackleft}{\kern0pt}{\isadigit{1}}{\isadigit{0}}{\isachardot}{\kern0pt}{\isachardot}{\kern0pt}{\isacharless}{\kern0pt}{\isadigit{1}}{\isadigit{2}}\ {\isacharplus}{\kern0pt}\ {\isadigit{2}}\ {\isacharasterisk}{\kern0pt}\ \isavar{n}{\isacharbrackright}{\kern0pt}\ {\isacharparenleft}{\kern0pt}{\isasymlambda}\isabound{k}{\isachardot}{\kern0pt}\ {\isasymlbrace}\isaconst{stwAnte}\ \isabound{k}\ {\isacharparenleft}{\kern0pt}\isaconst{map}\ \isaconst{trmVar}\ {\isacharbrackleft}{\kern0pt}{\isadigit{0}}{\isachardot}{\kern0pt}{\isachardot}{\kern0pt}{\isacharless}{\kern0pt}\isaconst{stwAr}\ \isabound{k}{\isacharbrackright}{\kern0pt}{\isacharparenright}{\kern0pt}{\isasymrbrace}{\isacharparenright}{\kern0pt}{\isacharparenright}{\kern0pt}\ {\isacharparenleft}{\kern0pt}\isaconst{hostLx}\ {\isacharparenleft}{\kern0pt}\isaconst{finMemIdx}\ {\isacharbrackleft}{\kern0pt}{\isadigit{1}}{\isadigit{0}}{\isachardot}{\kern0pt}{\isachardot}{\kern0pt}{\isacharless}{\kern0pt}{\isadigit{1}}{\isadigit{2}}\ {\isacharplus}{\kern0pt}\ {\isadigit{2}}\ {\isacharasterisk}{\kern0pt}\ \isavar{n}{\isacharbrackright}{\kern0pt}{\isacharparenright}{\kern0pt}\ {\isacharparenleft}{\kern0pt}\isaconst{chkGfixXIdx}\ {\isacharparenleft}{\kern0pt}\isaconst{miG}\ {\isacharparenleft}{\kern0pt}\isaconst{finMemIdx}\ {\isacharbrackleft}{\kern0pt}{\isadigit{1}}{\isadigit{0}}{\isachardot}{\kern0pt}{\isachardot}{\kern0pt}{\isacharless}{\kern0pt}{\isadigit{1}}{\isadigit{2}}\ {\isacharplus}{\kern0pt}\ {\isadigit{2}}\ {\isacharasterisk}{\kern0pt}\ \isavar{n}{\isacharbrackright}{\kern0pt}{\isacharparenright}{\kern0pt}{\isacharparenright}{\kern0pt}\ {\isacharparenleft}{\kern0pt}\isaconst{finTabIdx}\ {\isacharbrackleft}{\kern0pt}{\isadigit{1}}{\isadigit{0}}{\isachardot}{\kern0pt}{\isachardot}{\kern0pt}{\isacharless}{\kern0pt}{\isadigit{1}}{\isadigit{2}}\ {\isacharplus}{\kern0pt}\ {\isadigit{2}}\ {\isacharasterisk}{\kern0pt}\ \isavar{n}{\isacharbrackright}{\kern0pt}\ \isaconst{stwAr}{\isacharparenright}{\kern0pt}\ {\isacharparenleft}{\kern0pt}\isaconst{wftXdIdx}\ {\isacharparenleft}{\kern0pt}\isaconst{miG}\ {\isacharparenleft}{\kern0pt}\isaconst{finMemIdx}\ {\isacharbrackleft}{\kern0pt}{\isadigit{1}}{\isadigit{0}}{\isachardot}{\kern0pt}{\isachardot}{\kern0pt}{\isacharless}{\kern0pt}{\isadigit{1}}{\isadigit{2}}\ {\isacharplus}{\kern0pt}\ {\isadigit{2}}\ {\isacharasterisk}{\kern0pt}\ \isavar{n}{\isacharbrackright}{\kern0pt}{\isacharparenright}{\kern0pt}{\isacharparenright}{\kern0pt}{\isacharparenright}{\kern0pt}{\isacharparenright}{\kern0pt}{\isacharparenright}{\kern0pt}{\isacharparenright}{\kern0pt}{\isacharparenright}{\kern0pt}\ {\isacharparenleft}{\kern0pt}\isactrlbold n{\isasymlbrace}\isavar{P}{\isasymrbrace}{\isacharparenright}{\kern0pt}\ {\isacharparenleft}{\kern0pt}\isactrlbold n{\isasymlbrace}\isavar{c}{\isasymrbrace}{\isacharparenright}{\kern0pt}{\isacharparenright}{\kern0pt}\ {\isacharequal}{\kern0pt}\ \isaconst{prf{\isacharunderscore}{\kern0pt}derives{\isachardot}{\kern0pt}proves}\ {\isacharparenleft}{\kern0pt}\isaconst{sri{\isacharunderscore}{\kern0pt}host{\isachardot}{\kern0pt}sri{\isacharunderscore}{\kern0pt}derives}\ {\isacharparenleft}{\kern0pt}\isaconst{stwE}\ \isavar{n}{\isacharparenright}{\kern0pt}\ \isaconst{stwAr}\ \isaconst{stwAnte}\ {\isacharparenleft}{\kern0pt}\isaconst{sri{\isacharunderscore}{\kern0pt}tab{\isachardot}{\kern0pt}sgf{\isacharunderscore}{\kern0pt}gfix}\ {\isacharparenleft}{\kern0pt}\isaconst{stwE}\ \isavar{n}{\isacharparenright}{\kern0pt}\ \isaconst{stwAr}{\isacharparenright}{\kern0pt}\ {\isacharparenleft}{\kern0pt}{\isasymlambda}{\isacharunderscore}{\kern0pt}\ {\isacharunderscore}{\kern0pt}{\isachardot}{\kern0pt}\ {\isacharbrackleft}{\kern0pt}{\isacharbrackright}{\kern0pt}{\isacharparenright}{\kern0pt}{\isacharparenright}{\kern0pt}\ \isavar{P}\ {\isasymemptyset}\ \isavar{c}}%
}%
\SNIP{SIGA-Paper-Statements:thm:stw-consistent-0}{%
\isakeywordONE{thm}\isamarkupfalse%
\ stw{\isacharunderscore}{\kern0pt}consistent%
\isanewline%
}%
\SNIP{SIGA-Paper-Statements:thm:stw-consistent-1}{%
\isa{{\isasymnot}\ \isaconst{prf{\isacharunderscore}{\kern0pt}derives{\isachardot}{\kern0pt}entails}\ {\isacharparenleft}{\kern0pt}\isaconst{sri{\isacharunderscore}{\kern0pt}host{\isachardot}{\kern0pt}sri{\isacharunderscore}{\kern0pt}derives}\ {\isacharparenleft}{\kern0pt}\isaconst{stwE}\ \isavar{n}{\isacharparenright}{\kern0pt}\ \isaconst{stwAr}\ \isaconst{stwAnte}\ {\isacharparenleft}{\kern0pt}\isaconst{sri{\isacharunderscore}{\kern0pt}tab{\isachardot}{\kern0pt}sgf{\isacharunderscore}{\kern0pt}gfix}\ {\isacharparenleft}{\kern0pt}\isaconst{stwE}\ \isavar{n}{\isacharparenright}{\kern0pt}\ \isaconst{stwAr}{\isacharparenright}{\kern0pt}\ {\isacharparenleft}{\kern0pt}{\isasymlambda}{\isacharunderscore}{\kern0pt}\ {\isacharunderscore}{\kern0pt}{\isachardot}{\kern0pt}\ {\isacharbrackleft}{\kern0pt}{\isacharbrackright}{\kern0pt}{\isacharparenright}{\kern0pt}{\isacharparenright}{\kern0pt}\ {\isasymemptyset}\ {\isacharparenleft}{\kern0pt}\isactrlbold {\isadigit{0}}\ \isactrlbold {\isacharequal}{\kern0pt}\ \isactrlbold n\isaconst{Suc}\ {\isadigit{0}}{\isacharparenright}{\kern0pt}}%
}%
\SNIP{SIGA-Paper-Statements:thm:stw-goedel2-0}{%
\isakeywordONE{thm}\isamarkupfalse%
\ stw{\isacharunderscore}{\kern0pt}goedel{\isadigit{2}}%
\isanewline%
}%
\SNIP{SIGA-Paper-Statements:thm:stw-goedel2-1}{%
\isa{{\isasymnot}\ \isaconst{prf{\isacharunderscore}{\kern0pt}derives{\isachardot}{\kern0pt}entails}\ {\isacharparenleft}{\kern0pt}\isaconst{sri{\isacharunderscore}{\kern0pt}host{\isachardot}{\kern0pt}sri{\isacharunderscore}{\kern0pt}derives}\ {\isacharparenleft}{\kern0pt}\isaconst{stwE}\ \isavar{n}{\isacharparenright}{\kern0pt}\ \isaconst{stwAr}\ \isaconst{stwAnte}\ {\isacharparenleft}{\kern0pt}\isaconst{sri{\isacharunderscore}{\kern0pt}tab{\isachardot}{\kern0pt}sgf{\isacharunderscore}{\kern0pt}gfix}\ {\isacharparenleft}{\kern0pt}\isaconst{stwE}\ \isavar{n}{\isacharparenright}{\kern0pt}\ \isaconst{stwAr}{\isacharparenright}{\kern0pt}\ {\isacharparenleft}{\kern0pt}{\isasymlambda}{\isacharunderscore}{\kern0pt}\ {\isacharunderscore}{\kern0pt}{\isachardot}{\kern0pt}\ {\isacharbrackleft}{\kern0pt}{\isacharbrackright}{\kern0pt}{\isacharparenright}{\kern0pt}{\isacharparenright}{\kern0pt}\ {\isasymemptyset}\ {\isacharparenleft}{\kern0pt}\isactrlbold A\ \isactrlbold {\isasymcdot}\ {\isacharparenleft}{\kern0pt}\isactrlbold {\isasymlambda}{\isacharparenleft}{\kern0pt}\isactrlbold {\isasymnot}\isaconst{iChkD}\ {\isacharparenleft}{\kern0pt}\isaconst{drvChkIdxG}\ {\isacharparenleft}{\kern0pt}\isaconst{hostL}\ {\isacharparenleft}{\kern0pt}\isaconst{finMemIdx}\ {\isacharbrackleft}{\kern0pt}{\isadigit{1}}{\isadigit{0}}{\isachardot}{\kern0pt}{\isachardot}{\kern0pt}{\isacharless}{\kern0pt}{\isadigit{1}}{\isadigit{2}}\ {\isacharplus}{\kern0pt}\ {\isadigit{2}}\ {\isacharasterisk}{\kern0pt}\ \isavar{n}{\isacharbrackright}{\kern0pt}{\isacharparenright}{\kern0pt}\ {\isacharparenleft}{\kern0pt}\isaconst{finTabIdx}\ {\isacharbrackleft}{\kern0pt}{\isadigit{1}}{\isadigit{0}}{\isachardot}{\kern0pt}{\isachardot}{\kern0pt}{\isacharless}{\kern0pt}{\isadigit{1}}{\isadigit{2}}\ {\isacharplus}{\kern0pt}\ {\isadigit{2}}\ {\isacharasterisk}{\kern0pt}\ \isavar{n}{\isacharbrackright}{\kern0pt}\ \isaconst{stwAr}{\isacharparenright}{\kern0pt}\ {\isacharparenleft}{\kern0pt}\isaconst{finTabIdx}\ {\isacharbrackleft}{\kern0pt}{\isadigit{1}}{\isadigit{0}}{\isachardot}{\kern0pt}{\isachardot}{\kern0pt}{\isacharless}{\kern0pt}{\isadigit{1}}{\isadigit{2}}\ {\isacharplus}{\kern0pt}\ {\isadigit{2}}\ {\isacharasterisk}{\kern0pt}\ \isavar{n}{\isacharbrackright}{\kern0pt}\ {\isacharparenleft}{\kern0pt}{\isasymlambda}\isabound{k}{\isachardot}{\kern0pt}\ {\isasymlbrace}\isaconst{stwAnte}\ \isabound{k}\ {\isacharparenleft}{\kern0pt}\isaconst{map}\ \isaconst{trmVar}\ {\isacharbrackleft}{\kern0pt}{\isadigit{0}}{\isachardot}{\kern0pt}{\isachardot}{\kern0pt}{\isacharless}{\kern0pt}\isaconst{stwAr}\ \isabound{k}{\isacharbrackright}{\kern0pt}{\isacharparenright}{\kern0pt}{\isasymrbrace}{\isacharparenright}{\kern0pt}{\isacharparenright}{\kern0pt}\ {\isacharparenleft}{\kern0pt}\isaconst{hostLx}\ {\isacharparenleft}{\kern0pt}\isaconst{finMemIdx}\ {\isacharbrackleft}{\kern0pt}{\isadigit{1}}{\isadigit{0}}{\isachardot}{\kern0pt}{\isachardot}{\kern0pt}{\isacharless}{\kern0pt}{\isadigit{1}}{\isadigit{2}}\ {\isacharplus}{\kern0pt}\ {\isadigit{2}}\ {\isacharasterisk}{\kern0pt}\ \isavar{n}{\isacharbrackright}{\kern0pt}{\isacharparenright}{\kern0pt}\ {\isacharparenleft}{\kern0pt}\isaconst{chkGfixXIdx}\ {\isacharparenleft}{\kern0pt}\isaconst{miG}\ {\isacharparenleft}{\kern0pt}\isaconst{finMemIdx}\ {\isacharbrackleft}{\kern0pt}{\isadigit{1}}{\isadigit{0}}{\isachardot}{\kern0pt}{\isachardot}{\kern0pt}{\isacharless}{\kern0pt}{\isadigit{1}}{\isadigit{2}}\ {\isacharplus}{\kern0pt}\ {\isadigit{2}}\ {\isacharasterisk}{\kern0pt}\ \isavar{n}{\isacharbrackright}{\kern0pt}{\isacharparenright}{\kern0pt}{\isacharparenright}{\kern0pt}\ {\isacharparenleft}{\kern0pt}\isaconst{finTabIdx}\ {\isacharbrackleft}{\kern0pt}{\isadigit{1}}{\isadigit{0}}{\isachardot}{\kern0pt}{\isachardot}{\kern0pt}{\isacharless}{\kern0pt}{\isadigit{1}}{\isadigit{2}}\ {\isacharplus}{\kern0pt}\ {\isadigit{2}}\ {\isacharasterisk}{\kern0pt}\ \isavar{n}{\isacharbrackright}{\kern0pt}\ \isaconst{stwAr}{\isacharparenright}{\kern0pt}\ {\isacharparenleft}{\kern0pt}\isaconst{wftXdIdx}\ {\isacharparenleft}{\kern0pt}\isaconst{miG}\ {\isacharparenleft}{\kern0pt}\isaconst{finMemIdx}\ {\isacharbrackleft}{\kern0pt}{\isadigit{1}}{\isadigit{0}}{\isachardot}{\kern0pt}{\isachardot}{\kern0pt}{\isacharless}{\kern0pt}{\isadigit{1}}{\isadigit{2}}\ {\isacharplus}{\kern0pt}\ {\isadigit{2}}\ {\isacharasterisk}{\kern0pt}\ \isavar{n}{\isacharbrackright}{\kern0pt}{\isacharparenright}{\kern0pt}{\isacharparenright}{\kern0pt}{\isacharparenright}{\kern0pt}{\isacharparenright}{\kern0pt}{\isacharparenright}{\kern0pt}{\isacharparenright}{\kern0pt}{\isacharparenright}{\kern0pt}\ \isactrlbold v\isactrlsub {\isadigit{0}}\ \isaconst{cEq{\isadigit{0}}{\isadigit{1}}}{\isacharparenright}{\kern0pt}{\isacharparenright}{\kern0pt}{\isacharparenright}{\kern0pt}}%
}%
\SNIP{SIGA-Paper-Statements:thm:stw-pair-0}{%
\isakeywordONE{thm}\isamarkupfalse%
\ stw{\isacharunderscore}{\kern0pt}pair%
\isanewline%
}%
\SNIP{SIGA-Paper-Statements:thm:stw-pair-1}{%
\isa{{\isasymforall}\isabound{Chk}{\isachardot}{\kern0pt}\ \isabound{Chk}\ {\isacharequal}{\kern0pt}\ \isaconst{drvChkIdxG}\ {\isacharparenleft}{\kern0pt}\isaconst{hostL}\ {\isacharparenleft}{\kern0pt}\isaconst{finMemIdx}\ {\isacharbrackleft}{\kern0pt}{\isadigit{1}}{\isadigit{0}}{\isachardot}{\kern0pt}{\isachardot}{\kern0pt}{\isacharless}{\kern0pt}{\isadigit{1}}{\isadigit{2}}\ {\isacharplus}{\kern0pt}\ {\isadigit{2}}\ {\isacharasterisk}{\kern0pt}\ \isavar{n}{\isacharbrackright}{\kern0pt}{\isacharparenright}{\kern0pt}\ {\isacharparenleft}{\kern0pt}\isaconst{finTabIdx}\ {\isacharbrackleft}{\kern0pt}{\isadigit{1}}{\isadigit{0}}{\isachardot}{\kern0pt}{\isachardot}{\kern0pt}{\isacharless}{\kern0pt}{\isadigit{1}}{\isadigit{2}}\ {\isacharplus}{\kern0pt}\ {\isadigit{2}}\ {\isacharasterisk}{\kern0pt}\ \isavar{n}{\isacharbrackright}{\kern0pt}\ \isaconst{stwAr}{\isacharparenright}{\kern0pt}\ {\isacharparenleft}{\kern0pt}\isaconst{finTabIdx}\ {\isacharbrackleft}{\kern0pt}{\isadigit{1}}{\isadigit{0}}{\isachardot}{\kern0pt}{\isachardot}{\kern0pt}{\isacharless}{\kern0pt}{\isadigit{1}}{\isadigit{2}}\ {\isacharplus}{\kern0pt}\ {\isadigit{2}}\ {\isacharasterisk}{\kern0pt}\ \isavar{n}{\isacharbrackright}{\kern0pt}\ {\isacharparenleft}{\kern0pt}{\isasymlambda}\isabound{k}{\isachardot}{\kern0pt}\ {\isasymlbrace}\isaconst{stwAnte}\ \isabound{k}\ {\isacharparenleft}{\kern0pt}\isaconst{map}\ \isaconst{trmVar}\ {\isacharbrackleft}{\kern0pt}{\isadigit{0}}{\isachardot}{\kern0pt}{\isachardot}{\kern0pt}{\isacharless}{\kern0pt}\isaconst{stwAr}\ \isabound{k}{\isacharbrackright}{\kern0pt}{\isacharparenright}{\kern0pt}{\isasymrbrace}{\isacharparenright}{\kern0pt}{\isacharparenright}{\kern0pt}\ {\isacharparenleft}{\kern0pt}\isaconst{hostLx}\ {\isacharparenleft}{\kern0pt}\isaconst{finMemIdx}\ {\isacharbrackleft}{\kern0pt}{\isadigit{1}}{\isadigit{0}}{\isachardot}{\kern0pt}{\isachardot}{\kern0pt}{\isacharless}{\kern0pt}{\isadigit{1}}{\isadigit{2}}\ {\isacharplus}{\kern0pt}\ {\isadigit{2}}\ {\isacharasterisk}{\kern0pt}\ \isavar{n}{\isacharbrackright}{\kern0pt}{\isacharparenright}{\kern0pt}\ {\isacharparenleft}{\kern0pt}\isaconst{chkGfixXIdx}\ {\isacharparenleft}{\kern0pt}\isaconst{miG}\ {\isacharparenleft}{\kern0pt}\isaconst{finMemIdx}\ {\isacharbrackleft}{\kern0pt}{\isadigit{1}}{\isadigit{0}}{\isachardot}{\kern0pt}{\isachardot}{\kern0pt}{\isacharless}{\kern0pt}{\isadigit{1}}{\isadigit{2}}\ {\isacharplus}{\kern0pt}\ {\isadigit{2}}\ {\isacharasterisk}{\kern0pt}\ \isavar{n}{\isacharbrackright}{\kern0pt}{\isacharparenright}{\kern0pt}{\isacharparenright}{\kern0pt}\ {\isacharparenleft}{\kern0pt}\isaconst{finTabIdx}\ {\isacharbrackleft}{\kern0pt}{\isadigit{1}}{\isadigit{0}}{\isachardot}{\kern0pt}{\isachardot}{\kern0pt}{\isacharless}{\kern0pt}{\isadigit{1}}{\isadigit{2}}\ {\isacharplus}{\kern0pt}\ {\isadigit{2}}\ {\isacharasterisk}{\kern0pt}\ \isavar{n}{\isacharbrackright}{\kern0pt}\ \isaconst{stwAr}{\isacharparenright}{\kern0pt}\ {\isacharparenleft}{\kern0pt}\isaconst{wftXdIdx}\ {\isacharparenleft}{\kern0pt}\isaconst{miG}\ {\isacharparenleft}{\kern0pt}\isaconst{finMemIdx}\ {\isacharbrackleft}{\kern0pt}{\isadigit{1}}{\isadigit{0}}{\isachardot}{\kern0pt}{\isachardot}{\kern0pt}{\isacharless}{\kern0pt}{\isadigit{1}}{\isadigit{2}}\ {\isacharplus}{\kern0pt}\ {\isadigit{2}}\ {\isacharasterisk}{\kern0pt}\ \isavar{n}{\isacharbrackright}{\kern0pt}{\isacharparenright}{\kern0pt}{\isacharparenright}{\kern0pt}{\isacharparenright}{\kern0pt}{\isacharparenright}{\kern0pt}{\isacharparenright}{\kern0pt}{\isacharparenright}{\kern0pt}\ {\isasymlongrightarrow}\ \isaconst{prf{\isacharunderscore}{\kern0pt}derives{\isachardot}{\kern0pt}entails}\ {\isacharparenleft}{\kern0pt}\isaconst{sri{\isacharunderscore}{\kern0pt}host{\isachardot}{\kern0pt}sri{\isacharunderscore}{\kern0pt}derives}\ {\isacharparenleft}{\kern0pt}\isaconst{stwE}\ {\isacharparenleft}{\kern0pt}\isaconst{Suc}\ \isavar{n}{\isacharparenright}{\kern0pt}{\isacharparenright}{\kern0pt}\ \isaconst{stwAr}\ \isaconst{stwAnte}\ {\isacharparenleft}{\kern0pt}\isaconst{sri{\isacharunderscore}{\kern0pt}tab{\isachardot}{\kern0pt}sgf{\isacharunderscore}{\kern0pt}gfix}\ {\isacharparenleft}{\kern0pt}\isaconst{stwE}\ {\isacharparenleft}{\kern0pt}\isaconst{Suc}\ \isavar{n}{\isacharparenright}{\kern0pt}{\isacharparenright}{\kern0pt}\ \isaconst{stwAr}{\isacharparenright}{\kern0pt}\ {\isacharparenleft}{\kern0pt}{\isasymlambda}{\isacharunderscore}{\kern0pt}\ {\isacharunderscore}{\kern0pt}{\isachardot}{\kern0pt}\ {\isacharbrackleft}{\kern0pt}{\isacharbrackright}{\kern0pt}{\isacharparenright}{\kern0pt}{\isacharparenright}{\kern0pt}\ {\isasymemptyset}\ {\isacharparenleft}{\kern0pt}\isactrlbold A\ \isactrlbold {\isasymcdot}\ {\isacharparenleft}{\kern0pt}\isactrlbold {\isasymlambda}{\isacharparenleft}{\kern0pt}\isactrlbold {\isasymnot}\isaconst{iChkD}\ \isabound{Chk}\ \isactrlbold v\isactrlsub {\isadigit{0}}\ \isaconst{cEq{\isadigit{0}}{\isadigit{1}}}{\isacharparenright}{\kern0pt}{\isacharparenright}{\kern0pt}{\isacharparenright}{\kern0pt}\ {\isasymand}\ {\isasymnot}\ \isaconst{prf{\isacharunderscore}{\kern0pt}derives{\isachardot}{\kern0pt}entails}\ {\isacharparenleft}{\kern0pt}\isaconst{sri{\isacharunderscore}{\kern0pt}host{\isachardot}{\kern0pt}sri{\isacharunderscore}{\kern0pt}derives}\ {\isacharparenleft}{\kern0pt}\isaconst{stwE}\ \isavar{n}{\isacharparenright}{\kern0pt}\ \isaconst{stwAr}\ \isaconst{stwAnte}\ {\isacharparenleft}{\kern0pt}\isaconst{sri{\isacharunderscore}{\kern0pt}tab{\isachardot}{\kern0pt}sgf{\isacharunderscore}{\kern0pt}gfix}\ {\isacharparenleft}{\kern0pt}\isaconst{stwE}\ \isavar{n}{\isacharparenright}{\kern0pt}\ \isaconst{stwAr}{\isacharparenright}{\kern0pt}\ {\isacharparenleft}{\kern0pt}{\isasymlambda}{\isacharunderscore}{\kern0pt}\ {\isacharunderscore}{\kern0pt}{\isachardot}{\kern0pt}\ {\isacharbrackleft}{\kern0pt}{\isacharbrackright}{\kern0pt}{\isacharparenright}{\kern0pt}{\isacharparenright}{\kern0pt}\ {\isasymemptyset}\ {\isacharparenleft}{\kern0pt}\isactrlbold A\ \isactrlbold {\isasymcdot}\ {\isacharparenleft}{\kern0pt}\isactrlbold {\isasymlambda}{\isacharparenleft}{\kern0pt}\isactrlbold {\isasymnot}\isaconst{iChkD}\ \isabound{Chk}\ \isactrlbold v\isactrlsub {\isadigit{0}}\ \isaconst{cEq{\isadigit{0}}{\isadigit{1}}}{\isacharparenright}{\kern0pt}{\isacharparenright}{\kern0pt}{\isacharparenright}{\kern0pt}}%
}%
\SNIP{SIGA-Paper-Statements:thm:stw-pair-faithful-0}{%
\isakeywordONE{thm}\isamarkupfalse%
\ stw{\isacharunderscore}{\kern0pt}pair{\isacharunderscore}{\kern0pt}faithful%
\isanewline%
}%
\SNIP{SIGA-Paper-Statements:thm:stw-pair-faithful-1}{%
\isa{{\isasymforall}\isabound{Chk}{\isachardot}{\kern0pt}\ \isabound{Chk}\ {\isacharequal}{\kern0pt}\ \isaconst{drvChkIdxG}\ {\isacharparenleft}{\kern0pt}\isaconst{hostL}\ {\isacharparenleft}{\kern0pt}\isaconst{finMemIdx}\ {\isacharbrackleft}{\kern0pt}{\isadigit{1}}{\isadigit{0}}{\isachardot}{\kern0pt}{\isachardot}{\kern0pt}{\isacharless}{\kern0pt}{\isadigit{1}}{\isadigit{2}}\ {\isacharplus}{\kern0pt}\ {\isadigit{2}}\ {\isacharasterisk}{\kern0pt}\ \isavar{n}{\isacharbrackright}{\kern0pt}{\isacharparenright}{\kern0pt}\ {\isacharparenleft}{\kern0pt}\isaconst{finTabIdx}\ {\isacharbrackleft}{\kern0pt}{\isadigit{1}}{\isadigit{0}}{\isachardot}{\kern0pt}{\isachardot}{\kern0pt}{\isacharless}{\kern0pt}{\isadigit{1}}{\isadigit{2}}\ {\isacharplus}{\kern0pt}\ {\isadigit{2}}\ {\isacharasterisk}{\kern0pt}\ \isavar{n}{\isacharbrackright}{\kern0pt}\ \isaconst{stwAr}{\isacharparenright}{\kern0pt}\ {\isacharparenleft}{\kern0pt}\isaconst{finTabIdx}\ {\isacharbrackleft}{\kern0pt}{\isadigit{1}}{\isadigit{0}}{\isachardot}{\kern0pt}{\isachardot}{\kern0pt}{\isacharless}{\kern0pt}{\isadigit{1}}{\isadigit{2}}\ {\isacharplus}{\kern0pt}\ {\isadigit{2}}\ {\isacharasterisk}{\kern0pt}\ \isavar{n}{\isacharbrackright}{\kern0pt}\ {\isacharparenleft}{\kern0pt}{\isasymlambda}\isabound{k}{\isachardot}{\kern0pt}\ {\isasymlbrace}\isaconst{stwAnte}\ \isabound{k}\ {\isacharparenleft}{\kern0pt}\isaconst{map}\ \isaconst{trmVar}\ {\isacharbrackleft}{\kern0pt}{\isadigit{0}}{\isachardot}{\kern0pt}{\isachardot}{\kern0pt}{\isacharless}{\kern0pt}\isaconst{stwAr}\ \isabound{k}{\isacharbrackright}{\kern0pt}{\isacharparenright}{\kern0pt}{\isasymrbrace}{\isacharparenright}{\kern0pt}{\isacharparenright}{\kern0pt}\ {\isacharparenleft}{\kern0pt}\isaconst{hostLx}\ {\isacharparenleft}{\kern0pt}\isaconst{finMemIdx}\ {\isacharbrackleft}{\kern0pt}{\isadigit{1}}{\isadigit{0}}{\isachardot}{\kern0pt}{\isachardot}{\kern0pt}{\isacharless}{\kern0pt}{\isadigit{1}}{\isadigit{2}}\ {\isacharplus}{\kern0pt}\ {\isadigit{2}}\ {\isacharasterisk}{\kern0pt}\ \isavar{n}{\isacharbrackright}{\kern0pt}{\isacharparenright}{\kern0pt}\ {\isacharparenleft}{\kern0pt}\isaconst{chkGfixXIdx}\ {\isacharparenleft}{\kern0pt}\isaconst{miG}\ {\isacharparenleft}{\kern0pt}\isaconst{finMemIdx}\ {\isacharbrackleft}{\kern0pt}{\isadigit{1}}{\isadigit{0}}{\isachardot}{\kern0pt}{\isachardot}{\kern0pt}{\isacharless}{\kern0pt}{\isadigit{1}}{\isadigit{2}}\ {\isacharplus}{\kern0pt}\ {\isadigit{2}}\ {\isacharasterisk}{\kern0pt}\ \isavar{n}{\isacharbrackright}{\kern0pt}{\isacharparenright}{\kern0pt}{\isacharparenright}{\kern0pt}\ {\isacharparenleft}{\kern0pt}\isaconst{finTabIdx}\ {\isacharbrackleft}{\kern0pt}{\isadigit{1}}{\isadigit{0}}{\isachardot}{\kern0pt}{\isachardot}{\kern0pt}{\isacharless}{\kern0pt}{\isadigit{1}}{\isadigit{2}}\ {\isacharplus}{\kern0pt}\ {\isadigit{2}}\ {\isacharasterisk}{\kern0pt}\ \isavar{n}{\isacharbrackright}{\kern0pt}\ \isaconst{stwAr}{\isacharparenright}{\kern0pt}\ {\isacharparenleft}{\kern0pt}\isaconst{wftXdIdx}\ {\isacharparenleft}{\kern0pt}\isaconst{miG}\ {\isacharparenleft}{\kern0pt}\isaconst{finMemIdx}\ {\isacharbrackleft}{\kern0pt}{\isadigit{1}}{\isadigit{0}}{\isachardot}{\kern0pt}{\isachardot}{\kern0pt}{\isacharless}{\kern0pt}{\isadigit{1}}{\isadigit{2}}\ {\isacharplus}{\kern0pt}\ {\isadigit{2}}\ {\isacharasterisk}{\kern0pt}\ \isavar{n}{\isacharbrackright}{\kern0pt}{\isacharparenright}{\kern0pt}{\isacharparenright}{\kern0pt}{\isacharparenright}{\kern0pt}{\isacharparenright}{\kern0pt}{\isacharparenright}{\kern0pt}{\isacharparenright}{\kern0pt}\ {\isasymlongrightarrow}\ \isaconst{prf{\isacharunderscore}{\kern0pt}derives{\isachardot}{\kern0pt}entails}\ {\isacharparenleft}{\kern0pt}\isaconst{sri{\isacharunderscore}{\kern0pt}host{\isachardot}{\kern0pt}sri{\isacharunderscore}{\kern0pt}derives}\ {\isacharparenleft}{\kern0pt}\isaconst{stwE}\ {\isacharparenleft}{\kern0pt}\isaconst{Suc}\ \isavar{n}{\isacharparenright}{\kern0pt}{\isacharparenright}{\kern0pt}\ \isaconst{stwAr}\ \isaconst{stwAnte}\ {\isacharparenleft}{\kern0pt}\isaconst{sri{\isacharunderscore}{\kern0pt}tab{\isachardot}{\kern0pt}sgf{\isacharunderscore}{\kern0pt}gfix}\ {\isacharparenleft}{\kern0pt}\isaconst{stwE}\ {\isacharparenleft}{\kern0pt}\isaconst{Suc}\ \isavar{n}{\isacharparenright}{\kern0pt}{\isacharparenright}{\kern0pt}\ \isaconst{stwAr}{\isacharparenright}{\kern0pt}\ {\isacharparenleft}{\kern0pt}{\isasymlambda}{\isacharunderscore}{\kern0pt}\ {\isacharunderscore}{\kern0pt}{\isachardot}{\kern0pt}\ {\isacharbrackleft}{\kern0pt}{\isacharbrackright}{\kern0pt}{\isacharparenright}{\kern0pt}{\isacharparenright}{\kern0pt}\ {\isasymemptyset}\ {\isacharparenleft}{\kern0pt}\isactrlbold A\ \isactrlbold {\isasymcdot}\ {\isacharparenleft}{\kern0pt}\isactrlbold {\isasymlambda}{\isacharparenleft}{\kern0pt}\isactrlbold {\isasymnot}\isaconst{iChkD}\ \isabound{Chk}\ \isactrlbold v\isactrlsub {\isadigit{0}}\ \isaconst{cEq{\isadigit{0}}{\isadigit{1}}}{\isacharparenright}{\kern0pt}{\isacharparenright}{\kern0pt}{\isacharparenright}{\kern0pt}\ {\isasymand}\ {\isasymnot}\ \isaconst{prf{\isacharunderscore}{\kern0pt}derives{\isachardot}{\kern0pt}entails}\ {\isacharparenleft}{\kern0pt}\isaconst{sri{\isacharunderscore}{\kern0pt}host{\isachardot}{\kern0pt}sri{\isacharunderscore}{\kern0pt}derives}\ {\isacharparenleft}{\kern0pt}\isaconst{stwE}\ \isavar{n}{\isacharparenright}{\kern0pt}\ \isaconst{stwAr}\ \isaconst{stwAnte}\ {\isacharparenleft}{\kern0pt}\isaconst{sri{\isacharunderscore}{\kern0pt}tab{\isachardot}{\kern0pt}sgf{\isacharunderscore}{\kern0pt}gfix}\ {\isacharparenleft}{\kern0pt}\isaconst{stwE}\ \isavar{n}{\isacharparenright}{\kern0pt}\ \isaconst{stwAr}{\isacharparenright}{\kern0pt}\ {\isacharparenleft}{\kern0pt}{\isasymlambda}{\isacharunderscore}{\kern0pt}\ {\isacharunderscore}{\kern0pt}{\isachardot}{\kern0pt}\ {\isacharbrackleft}{\kern0pt}{\isacharbrackright}{\kern0pt}{\isacharparenright}{\kern0pt}{\isacharparenright}{\kern0pt}\ {\isasymemptyset}\ {\isacharparenleft}{\kern0pt}\isactrlbold A\ \isactrlbold {\isasymcdot}\ {\isacharparenleft}{\kern0pt}\isactrlbold {\isasymlambda}{\isacharparenleft}{\kern0pt}\isactrlbold {\isasymnot}\isaconst{iChkD}\ \isabound{Chk}\ \isactrlbold v\isactrlsub {\isadigit{0}}\ \isaconst{cEq{\isadigit{0}}{\isadigit{1}}}{\isacharparenright}{\kern0pt}{\isacharparenright}{\kern0pt}{\isacharparenright}{\kern0pt}\ {\isasymand}\ {\isacharparenleft}{\kern0pt}{\isasymforall}\isabound{P}\ \isabound{c}{\isachardot}{\kern0pt}\ {\isacharparenleft}{\kern0pt}{\isasymemptyset}\ {\isasymturnstile}\ \isaconst{iChkD}\ \isabound{Chk}\ {\isacharparenleft}{\kern0pt}\isactrlbold n{\isasymlbrace}\isabound{P}{\isasymrbrace}{\isacharparenright}{\kern0pt}\ {\isacharparenleft}{\kern0pt}\isactrlbold n{\isasymlbrace}\isabound{c}{\isasymrbrace}{\isacharparenright}{\kern0pt}{\isacharparenright}{\kern0pt}\ {\isacharequal}{\kern0pt}\ \isaconst{prf{\isacharunderscore}{\kern0pt}derives{\isachardot}{\kern0pt}proves}\ {\isacharparenleft}{\kern0pt}\isaconst{sri{\isacharunderscore}{\kern0pt}host{\isachardot}{\kern0pt}sri{\isacharunderscore}{\kern0pt}derives}\ {\isacharparenleft}{\kern0pt}\isaconst{stwE}\ \isavar{n}{\isacharparenright}{\kern0pt}\ \isaconst{stwAr}\ \isaconst{stwAnte}\ {\isacharparenleft}{\kern0pt}\isaconst{sri{\isacharunderscore}{\kern0pt}tab{\isachardot}{\kern0pt}sgf{\isacharunderscore}{\kern0pt}gfix}\ {\isacharparenleft}{\kern0pt}\isaconst{stwE}\ \isavar{n}{\isacharparenright}{\kern0pt}\ \isaconst{stwAr}{\isacharparenright}{\kern0pt}\ {\isacharparenleft}{\kern0pt}{\isasymlambda}{\isacharunderscore}{\kern0pt}\ {\isacharunderscore}{\kern0pt}{\isachardot}{\kern0pt}\ {\isacharbrackleft}{\kern0pt}{\isacharbrackright}{\kern0pt}{\isacharparenright}{\kern0pt}{\isacharparenright}{\kern0pt}\ \isabound{P}\ {\isasymemptyset}\ \isabound{c}{\isacharparenright}{\kern0pt}}%
}%
\SNIP{SIGA-Paper-Statements:thm:stw-incl-0}{%
\isakeywordONE{thm}\isamarkupfalse%
\ stw{\isacharunderscore}{\kern0pt}incl%
\isanewline%
}%
\SNIP{SIGA-Paper-Statements:thm:stw-incl-1}{%
\isa{{\isasymforall}\isabound{P}\ \isabound{{\isasymGamma}}\ \isabound{c}{\isachardot}{\kern0pt}\ \isaconst{sri{\isacharunderscore}{\kern0pt}host{\isachardot}{\kern0pt}sri{\isacharunderscore}{\kern0pt}derives}\ {\isacharparenleft}{\kern0pt}\isaconst{stwE}\ \isavar{n}{\isacharparenright}{\kern0pt}\ \isaconst{stwAr}\ \isaconst{stwAnte}\ {\isacharparenleft}{\kern0pt}\isaconst{sri{\isacharunderscore}{\kern0pt}tab{\isachardot}{\kern0pt}sgf{\isacharunderscore}{\kern0pt}gfix}\ {\isacharparenleft}{\kern0pt}\isaconst{stwE}\ \isavar{n}{\isacharparenright}{\kern0pt}\ \isaconst{stwAr}{\isacharparenright}{\kern0pt}\ {\isacharparenleft}{\kern0pt}{\isasymlambda}{\isacharunderscore}{\kern0pt}\ {\isacharunderscore}{\kern0pt}{\isachardot}{\kern0pt}\ {\isacharbrackleft}{\kern0pt}{\isacharbrackright}{\kern0pt}{\isacharparenright}{\kern0pt}\ \isabound{P}\ \isabound{{\isasymGamma}}\ \isabound{c}\ {\isasymlongrightarrow}\ \isaconst{sri{\isacharunderscore}{\kern0pt}host{\isachardot}{\kern0pt}sri{\isacharunderscore}{\kern0pt}derives}\ {\isacharparenleft}{\kern0pt}\isaconst{stwE}\ {\isacharparenleft}{\kern0pt}\isaconst{Suc}\ \isavar{n}{\isacharparenright}{\kern0pt}{\isacharparenright}{\kern0pt}\ \isaconst{stwAr}\ \isaconst{stwAnte}\ {\isacharparenleft}{\kern0pt}\isaconst{sri{\isacharunderscore}{\kern0pt}tab{\isachardot}{\kern0pt}sgf{\isacharunderscore}{\kern0pt}gfix}\ {\isacharparenleft}{\kern0pt}\isaconst{stwE}\ {\isacharparenleft}{\kern0pt}\isaconst{Suc}\ \isavar{n}{\isacharparenright}{\kern0pt}{\isacharparenright}{\kern0pt}\ \isaconst{stwAr}{\isacharparenright}{\kern0pt}\ {\isacharparenleft}{\kern0pt}{\isasymlambda}{\isacharunderscore}{\kern0pt}\ {\isacharunderscore}{\kern0pt}{\isachardot}{\kern0pt}\ {\isacharbrackleft}{\kern0pt}{\isacharbrackright}{\kern0pt}{\isacharparenright}{\kern0pt}\ \isabound{P}\ \isabound{{\isasymGamma}}\ \isabound{c}}%
}%
\SNIP{SIGA-Paper-Statements:thm:stw-incl-entails-0}{%
\isakeywordONE{thm}\isamarkupfalse%
\ stw{\isacharunderscore}{\kern0pt}incl{\isacharunderscore}{\kern0pt}entails%
\isanewline%
}%
\SNIP{SIGA-Paper-Statements:thm:stw-incl-entails-1}{%
\isa{{\isasymforall}\isabound{{\isasymGamma}}\ \isabound{c}{\isachardot}{\kern0pt}\ \isaconst{prf{\isacharunderscore}{\kern0pt}derives{\isachardot}{\kern0pt}entails}\ {\isacharparenleft}{\kern0pt}\isaconst{sri{\isacharunderscore}{\kern0pt}host{\isachardot}{\kern0pt}sri{\isacharunderscore}{\kern0pt}derives}\ {\isacharparenleft}{\kern0pt}\isaconst{stwE}\ \isavar{n}{\isacharparenright}{\kern0pt}\ \isaconst{stwAr}\ \isaconst{stwAnte}\ {\isacharparenleft}{\kern0pt}\isaconst{sri{\isacharunderscore}{\kern0pt}tab{\isachardot}{\kern0pt}sgf{\isacharunderscore}{\kern0pt}gfix}\ {\isacharparenleft}{\kern0pt}\isaconst{stwE}\ \isavar{n}{\isacharparenright}{\kern0pt}\ \isaconst{stwAr}{\isacharparenright}{\kern0pt}\ {\isacharparenleft}{\kern0pt}{\isasymlambda}{\isacharunderscore}{\kern0pt}\ {\isacharunderscore}{\kern0pt}{\isachardot}{\kern0pt}\ {\isacharbrackleft}{\kern0pt}{\isacharbrackright}{\kern0pt}{\isacharparenright}{\kern0pt}{\isacharparenright}{\kern0pt}\ \isabound{{\isasymGamma}}\ \isabound{c}\ {\isasymlongrightarrow}\ \isaconst{prf{\isacharunderscore}{\kern0pt}derives{\isachardot}{\kern0pt}entails}\ {\isacharparenleft}{\kern0pt}\isaconst{sri{\isacharunderscore}{\kern0pt}host{\isachardot}{\kern0pt}sri{\isacharunderscore}{\kern0pt}derives}\ {\isacharparenleft}{\kern0pt}\isaconst{stwE}\ {\isacharparenleft}{\kern0pt}\isaconst{Suc}\ \isavar{n}{\isacharparenright}{\kern0pt}{\isacharparenright}{\kern0pt}\ \isaconst{stwAr}\ \isaconst{stwAnte}\ {\isacharparenleft}{\kern0pt}\isaconst{sri{\isacharunderscore}{\kern0pt}tab{\isachardot}{\kern0pt}sgf{\isacharunderscore}{\kern0pt}gfix}\ {\isacharparenleft}{\kern0pt}\isaconst{stwE}\ {\isacharparenleft}{\kern0pt}\isaconst{Suc}\ \isavar{n}{\isacharparenright}{\kern0pt}{\isacharparenright}{\kern0pt}\ \isaconst{stwAr}{\isacharparenright}{\kern0pt}\ {\isacharparenleft}{\kern0pt}{\isasymlambda}{\isacharunderscore}{\kern0pt}\ {\isacharunderscore}{\kern0pt}{\isachardot}{\kern0pt}\ {\isacharbrackleft}{\kern0pt}{\isacharbrackright}{\kern0pt}{\isacharparenright}{\kern0pt}{\isacharparenright}{\kern0pt}\ \isabound{{\isasymGamma}}\ \isabound{c}}%
}%
\SNIP{SIGA-Paper-Statements:thm:stw-incl-le-0}{%
\isakeywordONE{thm}\isamarkupfalse%
\ stw{\isacharunderscore}{\kern0pt}incl{\isacharunderscore}{\kern0pt}le%
\isanewline%
}%
\SNIP{SIGA-Paper-Statements:thm:stw-incl-le-1}{%
\isa{\isavar{m}\ {\isasymle}\ \isavar{n}\ {\isasymLongrightarrow}\ {\isasymforall}\isabound{P}\ \isabound{{\isasymGamma}}\ \isabound{c}{\isachardot}{\kern0pt}\ \isaconst{sri{\isacharunderscore}{\kern0pt}host{\isachardot}{\kern0pt}sri{\isacharunderscore}{\kern0pt}derives}\ {\isacharparenleft}{\kern0pt}\isaconst{stwE}\ \isavar{m}{\isacharparenright}{\kern0pt}\ \isaconst{stwAr}\ \isaconst{stwAnte}\ {\isacharparenleft}{\kern0pt}\isaconst{sri{\isacharunderscore}{\kern0pt}tab{\isachardot}{\kern0pt}sgf{\isacharunderscore}{\kern0pt}gfix}\ {\isacharparenleft}{\kern0pt}\isaconst{stwE}\ \isavar{m}{\isacharparenright}{\kern0pt}\ \isaconst{stwAr}{\isacharparenright}{\kern0pt}\ {\isacharparenleft}{\kern0pt}{\isasymlambda}{\isacharunderscore}{\kern0pt}\ {\isacharunderscore}{\kern0pt}{\isachardot}{\kern0pt}\ {\isacharbrackleft}{\kern0pt}{\isacharbrackright}{\kern0pt}{\isacharparenright}{\kern0pt}\ \isabound{P}\ \isabound{{\isasymGamma}}\ \isabound{c}\ {\isasymlongrightarrow}\ \isaconst{sri{\isacharunderscore}{\kern0pt}host{\isachardot}{\kern0pt}sri{\isacharunderscore}{\kern0pt}derives}\ {\isacharparenleft}{\kern0pt}\isaconst{stwE}\ \isavar{n}{\isacharparenright}{\kern0pt}\ \isaconst{stwAr}\ \isaconst{stwAnte}\ {\isacharparenleft}{\kern0pt}\isaconst{sri{\isacharunderscore}{\kern0pt}tab{\isachardot}{\kern0pt}sgf{\isacharunderscore}{\kern0pt}gfix}\ {\isacharparenleft}{\kern0pt}\isaconst{stwE}\ \isavar{n}{\isacharparenright}{\kern0pt}\ \isaconst{stwAr}{\isacharparenright}{\kern0pt}\ {\isacharparenleft}{\kern0pt}{\isasymlambda}{\isacharunderscore}{\kern0pt}\ {\isacharunderscore}{\kern0pt}{\isachardot}{\kern0pt}\ {\isacharbrackleft}{\kern0pt}{\isacharbrackright}{\kern0pt}{\isacharparenright}{\kern0pt}\ \isabound{P}\ \isabound{{\isasymGamma}}\ \isabound{c}}%
}%
\SNIP{SIGA-Paper-Statements:context:rga+20-0}{%
\isakeywordONE{context}\isamarkupfalse%
\ rga%
}%
\SNIP{SIGA-Paper-Statements:thm:lvnTO-def-0}{%
\isakeywordONE{thm}\isamarkupfalse%
\ lvnTO{\isacharunderscore}{\kern0pt}def%
\isanewline%
}%
\SNIP{SIGA-Paper-Statements:thm:lvnTO-def-1}{%
\isa{\isaconst{lvnTO}\ \isavar{KU}\ \isavar{KH}\ \isavar{x}\ {\isasymequiv}\ \isaconst{trmGfix}\ {\isacharparenleft}{\kern0pt}\isaconst{c{\isadigit{3}}xPhi}\ {\isacharparenleft}{\kern0pt}\isaconst{lvnS}\ \isavar{KU}\ \isavar{KH}\ {\isacharparenleft}{\kern0pt}\isaconst{lift}\ {\isadigit{0}}\ {\isadigit{1}}{\isadigit{3}}\ \isavar{x}{\isacharparenright}{\kern0pt}\ {\isacharparenleft}{\kern0pt}\isaconst{lift}\ {\isadigit{0}}\ {\isadigit{1}}{\isadigit{6}}\ \isavar{x}{\isacharparenright}{\kern0pt}{\isacharparenright}{\kern0pt}{\isacharparenright}{\kern0pt}}%
}%
\SNIP{SIGA-Paper-Statements:thm:lvnG-def-0}{%
\isakeywordONE{thm}\isamarkupfalse%
\ lvnG{\isacharunderscore}{\kern0pt}def%
\isanewline%
}%
\SNIP{SIGA-Paper-Statements:thm:lvnG-def-1}{%
\isa{\isaconst{lvnG}\ {\isasymequiv}\ {\isasymlbrace}\isaconst{lvnZ}{\isasymrbrace}}%
}%
\SNIP{SIGA-Paper-Statements:thm:lvnKU-def-0}{%
\isakeywordONE{thm}\isamarkupfalse%
\ lvnKU{\isacharunderscore}{\kern0pt}def%
\isanewline%
}%
\SNIP{SIGA-Paper-Statements:thm:lvnKU-def-1}{%
\isa{\isaconst{lvnKU}\ {\isasymequiv}\ \isaconst{lvnDU}\ {\isacharparenleft}{\kern0pt}\isactrlbold n\isaconst{lvnG}{\isacharparenright}{\kern0pt}}%
}%
\SNIP{SIGA-Paper-Statements:thm:lvnKH-def-0}{%
\isakeywordONE{thm}\isamarkupfalse%
\ lvnKH{\isacharunderscore}{\kern0pt}def%
\isanewline%
}%
\SNIP{SIGA-Paper-Statements:thm:lvnKH-def-1}{%
\isa{\isaconst{lvnKH}\ {\isasymequiv}\ \isaconst{lvnDH}\ {\isacharparenleft}{\kern0pt}\isactrlbold n\isaconst{lvnG}{\isacharparenright}{\kern0pt}}%
}%
\SNIP{SIGA-Paper-Statements:thm:lvnAnte-def-0}{%
\isakeywordONE{thm}\isamarkupfalse%
\ lvnAnte{\isacharunderscore}{\kern0pt}def%
\isanewline%
}%
\SNIP{SIGA-Paper-Statements:thm:lvnAnte-def-1}{%
\isa{\isaconst{lvnAnte}\ \isavar{KU}\ \isavar{KH}\ \isavar{k}\ \isavar{ts}\ {\isasymequiv}\ if\ \isavar{k}\ {\isacharequal}{\kern0pt}\ {\isadigit{1}}{\isadigit{0}}\ then\ \isaconst{sri{\isacharunderscore}{\kern0pt}acc}\ \isaconst{sri{\isacharunderscore}{\kern0pt}ltR}\ \isactrlbold {\isasymcdot}\ \isaconst{hd}\ \isavar{ts}\ \isactrlbold {\isasymand}\ \isaconst{lvnTO}\ \isavar{KU}\ \isavar{KH}\ {\isacharparenleft}{\kern0pt}\isaconst{hd}\ \isavar{ts}{\isacharparenright}{\kern0pt}\ \isactrlbold {\isasymcdot}\ {\isacharparenleft}{\kern0pt}\isavar{ts}\ {\isacharbang}{\kern0pt}\ {\isadigit{1}}{\isacharparenright}{\kern0pt}\ else\ if\ \isavar{k}\ {\isacharequal}{\kern0pt}\ {\isadigit{1}}{\isadigit{1}}\ then\ \isaconst{lvnHL}\ {\isacharparenleft}{\kern0pt}\isaconst{lvnTO}\ \isavar{KU}\ \isavar{KH}\ {\isacharparenleft}{\kern0pt}\isaconst{hd}\ \isavar{ts}{\isacharparenright}{\kern0pt}{\isacharparenright}{\kern0pt}\ {\isacharparenleft}{\kern0pt}\isavar{ts}\ {\isacharbang}{\kern0pt}\ {\isadigit{1}}{\isacharparenright}{\kern0pt}\ {\isacharparenleft}{\kern0pt}\isavar{ts}\ {\isacharbang}{\kern0pt}\ {\isadigit{2}}{\isacharparenright}{\kern0pt}\ else\ \isactrlbold {\isadigit{0}}\ \isactrlbold {\isacharequal}{\kern0pt}\ \isactrlbold S\ \isactrlbold {\isadigit{0}}}%
}%
\SNIP{SIGA-Paper-Statements:thm:lvnAr-def-0}{%
\isakeywordONE{thm}\isamarkupfalse%
\ lvnAr{\isacharunderscore}{\kern0pt}def%
\isanewline%
}%
\SNIP{SIGA-Paper-Statements:thm:lvnAr-def-1}{%
\isa{\isaconst{lvnAr}\ \isavar{k}\ {\isasymequiv}\ if\ \isavar{k}\ {\isacharequal}{\kern0pt}\ {\isadigit{1}}{\isadigit{0}}\ then\ {\isadigit{2}}\ else\ {\isadigit{3}}}%
}%
\SNIP{SIGA-Paper-Statements:thm:lvnLv-def-0}{%
\isakeywordONE{thm}\isamarkupfalse%
\ lvnLv{\isacharunderscore}{\kern0pt}def%
\isanewline%
}%
\SNIP{SIGA-Paper-Statements:thm:lvnLv-def-1}{%
\isa{\isaconst{lvnLv}\ \isavar{k}\ {\isasymequiv}\ \isavar{k}\ {\isacharminus}{\kern0pt}\ {\isadigit{1}}{\isadigit{0}}}%
}%
\SNIP{SIGA-Paper-Statements:thm:lvn-tab-0}{%
\isakeywordONE{thm}\isamarkupfalse%
\ lvn{\isacharunderscore}{\kern0pt}tab%
\isanewline%
}%
\SNIP{SIGA-Paper-Statements:thm:lvn-tab-1}{%
\isa{{\isasymlbrakk}\isaconst{Syntax{\isacharunderscore}{\kern0pt}Term{\isachardot}{\kern0pt}closed}\ \isavar{KU}{\isacharsemicolon}{\kern0pt}\ \isaconst{Syntax{\isacharunderscore}{\kern0pt}Term{\isachardot}{\kern0pt}closed}\ \isavar{KH}{\isacharsemicolon}{\kern0pt}\ \isaconst{wft}\ \isavar{KU}{\isacharsemicolon}{\kern0pt}\ \isaconst{wft}\ \isavar{KH}{\isasymrbrakk}\ {\isasymLongrightarrow}\ \isaconst{sri{\isacharunderscore}{\kern0pt}tab}\ \isaconst{sri{\isacharunderscore}{\kern0pt}nlt}\ \isaconst{sri{\isacharunderscore}{\kern0pt}nR}\ {\isacharbraceleft}{\kern0pt}{\isadigit{1}}{\isadigit{0}}{\isacharcomma}{\kern0pt}\ {\isadigit{1}}{\isadigit{1}}{\isacharbraceright}{\kern0pt}\ \isaconst{lvnAr}\ \isaconst{lvnLv}\ {\isacharparenleft}{\kern0pt}\isaconst{lvnAnte}\ \isavar{KU}\ \isavar{KH}{\isacharparenright}{\kern0pt}}%
}%
\SNIP{SIGA-Paper-Statements:thm:lvnOK-def-0}{%
\isakeywordONE{thm}\isamarkupfalse%
\ lvnOK{\isacharunderscore}{\kern0pt}def%
\isanewline%
}%
\SNIP{SIGA-Paper-Statements:thm:lvnOK-def-1}{%
\isa{\isaconst{lvnOK}\ \isavar{bd}\ \isavar{n}\ {\isasymequiv}\ {\isasymforall}\isabound{{\isasymDelta}}\ \isabound{k}\ \isabound{u}\ \isabound{vs}\ \isabound{m}{\isachardot}{\kern0pt}\ \isabound{m}\ {\isasymle}\ \isavar{n}\ {\isasymlongrightarrow}\ \isabound{k}\ {\isasymin}\ {\isacharbraceleft}{\kern0pt}{\isadigit{1}}{\isadigit{0}}{\isacharcomma}{\kern0pt}\ {\isadigit{1}}{\isadigit{1}}{\isacharbraceright}{\kern0pt}\ {\isasymlongrightarrow}\ \isaconst{prf{\isacharunderscore}{\kern0pt}derives{\isachardot}{\kern0pt}entails}\ {\isacharparenleft}{\kern0pt}\isaconst{sri{\isacharunderscore}{\kern0pt}host{\isachardot}{\kern0pt}sri{\isacharunderscore}{\kern0pt}derives}\ {\isacharbraceleft}{\kern0pt}{\isadigit{1}}{\isadigit{0}}{\isacharcomma}{\kern0pt}\ {\isadigit{1}}{\isadigit{1}}{\isacharbraceright}{\kern0pt}\ \isaconst{lvnAr}\ {\isacharparenleft}{\kern0pt}\isaconst{lvnAnte}\ \isaconst{lvnKU}\ \isaconst{lvnKH}{\isacharparenright}{\kern0pt}\ {\isacharparenleft}{\kern0pt}\isaconst{sri{\isacharunderscore}{\kern0pt}tab{\isachardot}{\kern0pt}sgf{\isacharunderscore}{\kern0pt}gfix}\ {\isacharbraceleft}{\kern0pt}{\isadigit{1}}{\isadigit{0}}{\isacharcomma}{\kern0pt}\ {\isadigit{1}}{\isadigit{1}}{\isacharbraceright}{\kern0pt}\ \isaconst{lvnAr}{\isacharparenright}{\kern0pt}\ \isavar{bd}{\isacharparenright}{\kern0pt}\ \isabound{{\isasymDelta}}\ {\isacharparenleft}{\kern0pt}\isabound{u}\ \isactrlbold N{\isacharparenright}{\kern0pt}\ {\isasymlongrightarrow}\ \isaconst{prf{\isacharunderscore}{\kern0pt}derives{\isachardot}{\kern0pt}entails}\ {\isacharparenleft}{\kern0pt}\isaconst{sri{\isacharunderscore}{\kern0pt}host{\isachardot}{\kern0pt}sri{\isacharunderscore}{\kern0pt}derives}\ {\isacharbraceleft}{\kern0pt}{\isadigit{1}}{\isadigit{0}}{\isacharcomma}{\kern0pt}\ {\isadigit{1}}{\isadigit{1}}{\isacharbraceright}{\kern0pt}\ \isaconst{lvnAr}\ {\isacharparenleft}{\kern0pt}\isaconst{lvnAnte}\ \isaconst{lvnKU}\ \isaconst{lvnKH}{\isacharparenright}{\kern0pt}\ {\isacharparenleft}{\kern0pt}\isaconst{sri{\isacharunderscore}{\kern0pt}tab{\isachardot}{\kern0pt}sgf{\isacharunderscore}{\kern0pt}gfix}\ {\isacharbraceleft}{\kern0pt}{\isadigit{1}}{\isadigit{0}}{\isacharcomma}{\kern0pt}\ {\isadigit{1}}{\isadigit{1}}{\isacharbraceright}{\kern0pt}\ \isaconst{lvnAr}{\isacharparenright}{\kern0pt}\ \isavar{bd}{\isacharparenright}{\kern0pt}\ \isabound{{\isasymDelta}}\ {\isacharparenleft}{\kern0pt}\isaconst{sri{\isacharunderscore}{\kern0pt}ltR}\ \isactrlbold {\isasymcdot}\ \isabound{u}\ \isactrlbold {\isasymcdot}\ {\isacharparenleft}{\kern0pt}\isactrlbold n\isabound{m}{\isacharparenright}{\kern0pt}{\isacharparenright}{\kern0pt}\ {\isasymlongrightarrow}\ {\isacharparenleft}{\kern0pt}{\isasymforall}\isabound{{\isasymphi}}{\isasymin}\isaconst{set}\ {\isacharparenleft}{\kern0pt}\isavar{bd}\ \isabound{k}\ {\isacharparenleft}{\kern0pt}\isabound{u}\ {\isacharhash}{\kern0pt}\ \isabound{vs}{\isacharparenright}{\kern0pt}{\isacharparenright}{\kern0pt}{\isachardot}{\kern0pt}\ \isaconst{prf{\isacharunderscore}{\kern0pt}derives{\isachardot}{\kern0pt}entails}\ {\isacharparenleft}{\kern0pt}\isaconst{sri{\isacharunderscore}{\kern0pt}host{\isachardot}{\kern0pt}sri{\isacharunderscore}{\kern0pt}derives}\ {\isacharbraceleft}{\kern0pt}{\isadigit{1}}{\isadigit{0}}{\isacharcomma}{\kern0pt}\ {\isadigit{1}}{\isadigit{1}}{\isacharbraceright}{\kern0pt}\ \isaconst{lvnAr}\ {\isacharparenleft}{\kern0pt}\isaconst{lvnAnte}\ \isaconst{lvnKU}\ \isaconst{lvnKH}{\isacharparenright}{\kern0pt}\ {\isacharparenleft}{\kern0pt}\isaconst{sri{\isacharunderscore}{\kern0pt}tab{\isachardot}{\kern0pt}sgf{\isacharunderscore}{\kern0pt}gfix}\ {\isacharbraceleft}{\kern0pt}{\isadigit{1}}{\isadigit{0}}{\isacharcomma}{\kern0pt}\ {\isadigit{1}}{\isadigit{1}}{\isacharbraceright}{\kern0pt}\ \isaconst{lvnAr}{\isacharparenright}{\kern0pt}\ \isavar{bd}{\isacharparenright}{\kern0pt}\ \isabound{{\isasymDelta}}\ \isabound{{\isasymphi}}{\isacharparenright}{\kern0pt}}%
}%
\SNIP{SIGA-Paper-Statements:thm:lvnOK-empty-0}{%
\isakeywordONE{thm}\isamarkupfalse%
\ lvnOK{\isacharunderscore}{\kern0pt}empty%
\isanewline%
}%
\SNIP{SIGA-Paper-Statements:thm:lvnOK-empty-1}{%
\isa{\isaconst{lvnOK}\ {\isacharparenleft}{\kern0pt}{\isasymlambda}{\isacharunderscore}{\kern0pt}\ {\isacharunderscore}{\kern0pt}{\isachardot}{\kern0pt}\ {\isacharbrackleft}{\kern0pt}{\isacharbrackright}{\kern0pt}{\isacharparenright}{\kern0pt}\ \isavar{n}}%
}%
\SNIP{SIGA-Paper-Statements:thm:lvnOK-B-0}{%
\isakeywordONE{thm}\isamarkupfalse%
\ lvnOK{\isacharunderscore}{\kern0pt}B%
\isanewline%
}%
\SNIP{SIGA-Paper-Statements:thm:lvnOK-B-1}{%
\isa{\isavar{n}\ {\isasymle}\ \isavar{c}\ {\isasymLongrightarrow}\ \isaconst{lvnOK}\ {\isacharparenleft}{\kern0pt}\isaconst{lvnB}\ \isavar{c}{\isacharparenright}{\kern0pt}\ \isavar{n}}%
}%
\SNIP{SIGA-Paper-Statements:thm:lvnB-def-0}{%
\isakeywordONE{thm}\isamarkupfalse%
\ lvnB{\isacharunderscore}{\kern0pt}def%
\isanewline%
}%
\SNIP{SIGA-Paper-Statements:thm:lvnB-def-1}{%
\isa{\isaconst{lvnB}\ \isavar{a}\ \isavar{k}\ \isavar{ts}\ {\isasymequiv}\ if\ \isavar{k}\ {\isasymin}\ {\isacharbraceleft}{\kern0pt}{\isadigit{1}}{\isadigit{0}}{\isacharcomma}{\kern0pt}\ {\isadigit{1}}{\isadigit{1}}{\isacharbraceright}{\kern0pt}\ then\ {\isacharbrackleft}{\kern0pt}\isaconst{sri{\isacharunderscore}{\kern0pt}ltR}\ \isactrlbold {\isasymcdot}\ \isaconst{hd}\ \isavar{ts}\ \isactrlbold {\isasymcdot}\ {\isacharparenleft}{\kern0pt}\isactrlbold n\isavar{a}{\isacharparenright}{\kern0pt}{\isacharbrackright}{\kern0pt}\ else\ {\isacharbrackleft}{\kern0pt}{\isacharbrackright}{\kern0pt}}%
}%
\SNIP{SIGA-Paper-Statements:thm:lvnL-def-0}{%
\isakeywordONE{thm}\isamarkupfalse%
\ lvnL{\isacharunderscore}{\kern0pt}def%
\isanewline%
}%
\SNIP{SIGA-Paper-Statements:thm:lvnL-def-1}{%
\isa{\isaconst{lvnL}\ \isavar{a}\ {\isasymequiv}\ \isaconst{hostLG}\ {\isacharparenleft}{\kern0pt}\isaconst{finMemIdx}\ {\isacharbrackleft}{\kern0pt}{\isadigit{1}}{\isadigit{0}}{\isacharcomma}{\kern0pt}\ {\isadigit{1}}{\isadigit{1}}{\isacharbrackright}{\kern0pt}{\isacharparenright}{\kern0pt}\ {\isacharparenleft}{\kern0pt}\isaconst{finTabIdx}\ {\isacharbrackleft}{\kern0pt}{\isadigit{1}}{\isadigit{0}}{\isacharcomma}{\kern0pt}\ {\isadigit{1}}{\isadigit{1}}{\isacharbrackright}{\kern0pt}\ \isaconst{lvnAr}{\isacharparenright}{\kern0pt}\ {\isacharparenleft}{\kern0pt}\isaconst{finTabIdx}\ {\isacharbrackleft}{\kern0pt}{\isadigit{1}}{\isadigit{0}}{\isacharcomma}{\kern0pt}\ {\isadigit{1}}{\isadigit{1}}{\isacharbrackright}{\kern0pt}\ {\isacharparenleft}{\kern0pt}{\isasymlambda}\isabound{k}{\isachardot}{\kern0pt}\ {\isasymlbrace}\isaconst{lvnAnte}\ \isaconst{lvnKU}\ \isaconst{lvnKH}\ \isabound{k}\ {\isacharparenleft}{\kern0pt}\isaconst{map}\ \isaconst{trmVar}\ {\isacharbrackleft}{\kern0pt}{\isadigit{0}}{\isachardot}{\kern0pt}{\isachardot}{\kern0pt}{\isacharless}{\kern0pt}\isaconst{lvnAr}\ \isabound{k}{\isacharbrackright}{\kern0pt}{\isacharparenright}{\kern0pt}{\isasymrbrace}{\isacharparenright}{\kern0pt}{\isacharparenright}{\kern0pt}\ {\isacharparenleft}{\kern0pt}\isaconst{hostLx}\ {\isacharparenleft}{\kern0pt}\isaconst{finMemIdx}\ {\isacharbrackleft}{\kern0pt}{\isadigit{1}}{\isadigit{0}}{\isacharcomma}{\kern0pt}\ {\isadigit{1}}{\isadigit{1}}{\isacharbrackright}{\kern0pt}{\isacharparenright}{\kern0pt}\ {\isacharparenleft}{\kern0pt}\isaconst{chkGfixXIdx}\ {\isacharparenleft}{\kern0pt}\isaconst{miG}\ {\isacharparenleft}{\kern0pt}\isaconst{finMemIdx}\ {\isacharbrackleft}{\kern0pt}{\isadigit{1}}{\isadigit{0}}{\isacharcomma}{\kern0pt}\ {\isadigit{1}}{\isadigit{1}}{\isacharbrackright}{\kern0pt}{\isacharparenright}{\kern0pt}{\isacharparenright}{\kern0pt}\ {\isacharparenleft}{\kern0pt}\isaconst{finTabIdx}\ {\isacharbrackleft}{\kern0pt}{\isadigit{1}}{\isadigit{0}}{\isacharcomma}{\kern0pt}\ {\isadigit{1}}{\isadigit{1}}{\isacharbrackright}{\kern0pt}\ \isaconst{lvnAr}{\isacharparenright}{\kern0pt}\ {\isacharparenleft}{\kern0pt}\isaconst{wftXdIdx}\ {\isacharparenleft}{\kern0pt}\isaconst{miG}\ {\isacharparenleft}{\kern0pt}\isaconst{finMemIdx}\ {\isacharbrackleft}{\kern0pt}{\isadigit{1}}{\isadigit{0}}{\isacharcomma}{\kern0pt}\ {\isadigit{1}}{\isadigit{1}}{\isacharbrackright}{\kern0pt}{\isacharparenright}{\kern0pt}{\isacharparenright}{\kern0pt}{\isacharparenright}{\kern0pt}{\isacharparenright}{\kern0pt}{\isacharparenright}{\kern0pt}\ {\isacharparenleft}{\kern0pt}\isaconst{chkSriIBIdx}\ {\isacharparenleft}{\kern0pt}\isaconst{finMemIdx}\ {\isacharbrackleft}{\kern0pt}{\isadigit{1}}{\isadigit{0}}{\isacharcomma}{\kern0pt}\ {\isadigit{1}}{\isadigit{1}}{\isacharbrackright}{\kern0pt}{\isacharparenright}{\kern0pt}\ {\isacharparenleft}{\kern0pt}\isaconst{finTabIdx}\ {\isacharbrackleft}{\kern0pt}{\isadigit{1}}{\isadigit{0}}{\isacharcomma}{\kern0pt}\ {\isadigit{1}}{\isadigit{1}}{\isacharbrackright}{\kern0pt}\ \isaconst{lvnAr}{\isacharparenright}{\kern0pt}\ {\isacharparenleft}{\kern0pt}\isaconst{finTabIdx}\ {\isacharbrackleft}{\kern0pt}{\isadigit{1}}{\isadigit{0}}{\isacharcomma}{\kern0pt}\ {\isadigit{1}}{\isadigit{1}}{\isacharbrackright}{\kern0pt}\ {\isacharparenleft}{\kern0pt}{\isasymlambda}\isabound{k}{\isachardot}{\kern0pt}\ {\isasymlbrace}\isaconst{lvnAnte}\ \isaconst{lvnKU}\ \isaconst{lvnKH}\ \isabound{k}\ {\isacharparenleft}{\kern0pt}\isaconst{map}\ \isaconst{trmVar}\ {\isacharbrackleft}{\kern0pt}{\isadigit{0}}{\isachardot}{\kern0pt}{\isachardot}{\kern0pt}{\isacharless}{\kern0pt}\isaconst{lvnAr}\ \isabound{k}{\isacharbrackright}{\kern0pt}{\isacharparenright}{\kern0pt}{\isasymrbrace}{\isacharparenright}{\kern0pt}{\isacharparenright}{\kern0pt}\ \isavar{a}{\isacharparenright}{\kern0pt}}%
}%
\SNIP{SIGA-Paper-Statements:thm:lvnCon-def-0}{%
\isakeywordONE{thm}\isamarkupfalse%
\ lvnCon{\isacharunderscore}{\kern0pt}def%
\isanewline%
}%
\SNIP{SIGA-Paper-Statements:thm:lvnCon-def-1}{%
\isa{\isaconst{lvnCon}\ \isavar{a}\ {\isasymequiv}\ \isactrlbold A\ \isactrlbold {\isasymcdot}\ {\isacharparenleft}{\kern0pt}\isactrlbold {\isasymlambda}{\isacharparenleft}{\kern0pt}\isactrlbold {\isasymnot}\isaconst{iChkD}\ {\isacharparenleft}{\kern0pt}\isaconst{drvChkIdxG}\ {\isacharparenleft}{\kern0pt}\isaconst{lvnL}\ \isavar{a}{\isacharparenright}{\kern0pt}{\isacharparenright}{\kern0pt}\ \isactrlbold v\isactrlsub {\isadigit{0}}\ \isaconst{cEq{\isadigit{0}}{\isadigit{1}}}{\isacharparenright}{\kern0pt}{\isacharparenright}{\kern0pt}}%
}%
\SNIP{SIGA-Paper-Statements:thm:lvp-Con-0}{%
\isakeywordONE{thm}\isamarkupfalse%
\ lvp{\isacharunderscore}{\kern0pt}Con%
\isanewline%
}%
\SNIP{SIGA-Paper-Statements:thm:lvp-Con-1}{%
\isa{\isaconst{lvnOK}\ \isavar{bd}\ {\isacharparenleft}{\kern0pt}\isaconst{Suc}\ \isavar{a}{\isacharparenright}{\kern0pt}\ {\isasymLongrightarrow}\ \isaconst{prf{\isacharunderscore}{\kern0pt}derives{\isachardot}{\kern0pt}entails}\ {\isacharparenleft}{\kern0pt}\isaconst{sri{\isacharunderscore}{\kern0pt}host{\isachardot}{\kern0pt}sri{\isacharunderscore}{\kern0pt}derives}\ {\isacharbraceleft}{\kern0pt}{\isadigit{1}}{\isadigit{0}}{\isacharcomma}{\kern0pt}\ {\isadigit{1}}{\isadigit{1}}{\isacharbraceright}{\kern0pt}\ \isaconst{lvnAr}\ {\isacharparenleft}{\kern0pt}\isaconst{lvnAnte}\ \isaconst{lvnKU}\ \isaconst{lvnKH}{\isacharparenright}{\kern0pt}\ {\isacharparenleft}{\kern0pt}\isaconst{sri{\isacharunderscore}{\kern0pt}tab{\isachardot}{\kern0pt}sgf{\isacharunderscore}{\kern0pt}gfix}\ {\isacharbraceleft}{\kern0pt}{\isadigit{1}}{\isadigit{0}}{\isacharcomma}{\kern0pt}\ {\isadigit{1}}{\isadigit{1}}{\isacharbraceright}{\kern0pt}\ \isaconst{lvnAr}{\isacharparenright}{\kern0pt}\ \isavar{bd}{\isacharparenright}{\kern0pt}\ {\isasymemptyset}\ {\isacharparenleft}{\kern0pt}\isaconst{lvnCon}\ \isavar{a}{\isacharparenright}{\kern0pt}}%
}%
\SNIP{SIGA-Paper-Statements:thm:lvp-Con0-0}{%
\isakeywordONE{thm}\isamarkupfalse%
\ lvp{\isacharunderscore}{\kern0pt}Con{\isadigit{0}}%
\isanewline%
}%
\SNIP{SIGA-Paper-Statements:thm:lvp-Con0-1}{%
\isa{\isaconst{prf{\isacharunderscore}{\kern0pt}derives{\isachardot}{\kern0pt}entails}\ {\isacharparenleft}{\kern0pt}\isaconst{sri{\isacharunderscore}{\kern0pt}host{\isachardot}{\kern0pt}sri{\isacharunderscore}{\kern0pt}derives}\ {\isacharbraceleft}{\kern0pt}{\isadigit{1}}{\isadigit{0}}{\isacharcomma}{\kern0pt}\ {\isadigit{1}}{\isadigit{1}}{\isacharbraceright}{\kern0pt}\ \isaconst{lvnAr}\ {\isacharparenleft}{\kern0pt}\isaconst{lvnAnte}\ \isaconst{lvnKU}\ \isaconst{lvnKH}{\isacharparenright}{\kern0pt}\ {\isacharparenleft}{\kern0pt}\isaconst{sri{\isacharunderscore}{\kern0pt}tab{\isachardot}{\kern0pt}sgf{\isacharunderscore}{\kern0pt}gfix}\ {\isacharbraceleft}{\kern0pt}{\isadigit{1}}{\isadigit{0}}{\isacharcomma}{\kern0pt}\ {\isadigit{1}}{\isadigit{1}}{\isacharbraceright}{\kern0pt}\ \isaconst{lvnAr}{\isacharparenright}{\kern0pt}\ {\isacharparenleft}{\kern0pt}{\isasymlambda}{\isacharunderscore}{\kern0pt}\ {\isacharunderscore}{\kern0pt}{\isachardot}{\kern0pt}\ {\isacharbrackleft}{\kern0pt}{\isacharbrackright}{\kern0pt}{\isacharparenright}{\kern0pt}{\isacharparenright}{\kern0pt}\ {\isasymemptyset}\ {\isacharparenleft}{\kern0pt}\isaconst{lvnCon}\ \isavar{a}{\isacharparenright}{\kern0pt}}%
}%
\SNIP{SIGA-Paper-Statements:thm:lvn-L0-0}{%
\isakeywordONE{thm}\isamarkupfalse%
\ lvn{\isacharunderscore}{\kern0pt}L{\isadigit{0}}%
\isanewline%
}%
\SNIP{SIGA-Paper-Statements:thm:lvn-L0-1}{%
\isa{\isaconst{lvnOK}\ \isavar{bd}\ {\isadigit{1}}\ {\isasymLongrightarrow}\ \isaconst{prf{\isacharunderscore}{\kern0pt}derives{\isachardot}{\kern0pt}entails}\ {\isacharparenleft}{\kern0pt}\isaconst{sri{\isacharunderscore}{\kern0pt}host{\isachardot}{\kern0pt}sri{\isacharunderscore}{\kern0pt}derives}\ {\isacharbraceleft}{\kern0pt}{\isadigit{1}}{\isadigit{0}}{\isacharcomma}{\kern0pt}\ {\isadigit{1}}{\isadigit{1}}{\isacharbraceright}{\kern0pt}\ \isaconst{lvnAr}\ {\isacharparenleft}{\kern0pt}\isaconst{lvnAnte}\ \isaconst{lvnKU}\ \isaconst{lvnKH}{\isacharparenright}{\kern0pt}\ {\isacharparenleft}{\kern0pt}\isaconst{sri{\isacharunderscore}{\kern0pt}tab{\isachardot}{\kern0pt}sgf{\isacharunderscore}{\kern0pt}gfix}\ {\isacharbraceleft}{\kern0pt}{\isadigit{1}}{\isadigit{0}}{\isacharcomma}{\kern0pt}\ {\isadigit{1}}{\isadigit{1}}{\isacharbraceright}{\kern0pt}\ \isaconst{lvnAr}{\isacharparenright}{\kern0pt}\ \isavar{bd}{\isacharparenright}{\kern0pt}\ {\isasymemptyset}\ {\isacharparenleft}{\kern0pt}\isaconst{lvnCon}\ {\isadigit{0}}{\isacharparenright}{\kern0pt}}%
}%
\SNIP{SIGA-Paper-Statements:thm:lvn-faithful-0}{%
\isakeywordONE{thm}\isamarkupfalse%
\ lvn{\isacharunderscore}{\kern0pt}faithful%
\isanewline%
}%
\SNIP{SIGA-Paper-Statements:thm:lvn-faithful-1}{%
\isa{{\isacharparenleft}{\kern0pt}{\isasymemptyset}\ {\isasymturnstile}\ \isaconst{iChkD}\ {\isacharparenleft}{\kern0pt}\isaconst{drvChkIdxG}\ {\isacharparenleft}{\kern0pt}\isaconst{lvnL}\ \isavar{a}{\isacharparenright}{\kern0pt}{\isacharparenright}{\kern0pt}\ {\isacharparenleft}{\kern0pt}\isactrlbold n{\isasymlbrace}\isavar{P}{\isasymrbrace}{\isacharparenright}{\kern0pt}\ {\isacharparenleft}{\kern0pt}\isactrlbold n{\isasymlbrace}\isavar{c}{\isasymrbrace}{\isacharparenright}{\kern0pt}{\isacharparenright}{\kern0pt}\ {\isacharequal}{\kern0pt}\ \isaconst{prf{\isacharunderscore}{\kern0pt}derives{\isachardot}{\kern0pt}proves}\ {\isacharparenleft}{\kern0pt}\isaconst{sri{\isacharunderscore}{\kern0pt}host{\isachardot}{\kern0pt}sri{\isacharunderscore}{\kern0pt}derives}\ {\isacharbraceleft}{\kern0pt}{\isadigit{1}}{\isadigit{0}}{\isacharcomma}{\kern0pt}\ {\isadigit{1}}{\isadigit{1}}{\isacharbraceright}{\kern0pt}\ \isaconst{lvnAr}\ {\isacharparenleft}{\kern0pt}\isaconst{lvnAnte}\ \isaconst{lvnKU}\ \isaconst{lvnKH}{\isacharparenright}{\kern0pt}\ {\isacharparenleft}{\kern0pt}\isaconst{sri{\isacharunderscore}{\kern0pt}tab{\isachardot}{\kern0pt}sgf{\isacharunderscore}{\kern0pt}gfix}\ {\isacharbraceleft}{\kern0pt}{\isadigit{1}}{\isadigit{0}}{\isacharcomma}{\kern0pt}\ {\isadigit{1}}{\isadigit{1}}{\isacharbraceright}{\kern0pt}\ \isaconst{lvnAr}{\isacharparenright}{\kern0pt}\ {\isacharparenleft}{\kern0pt}\isaconst{lvnB}\ \isavar{a}{\isacharparenright}{\kern0pt}{\isacharparenright}{\kern0pt}\ \isavar{P}\ {\isasymemptyset}\ \isavar{c}}%
}%
\SNIP{SIGA-Paper-Statements:thm:lvn-consistent-0}{%
\isakeywordONE{thm}\isamarkupfalse%
\ lvn{\isacharunderscore}{\kern0pt}consistent%
\isanewline%
}%
\SNIP{SIGA-Paper-Statements:thm:lvn-consistent-1}{%
\isa{{\isasymnot}\ \isaconst{prf{\isacharunderscore}{\kern0pt}derives{\isachardot}{\kern0pt}entails}\ {\isacharparenleft}{\kern0pt}\isaconst{sri{\isacharunderscore}{\kern0pt}host{\isachardot}{\kern0pt}sri{\isacharunderscore}{\kern0pt}derives}\ {\isacharbraceleft}{\kern0pt}{\isadigit{1}}{\isadigit{0}}{\isacharcomma}{\kern0pt}\ {\isadigit{1}}{\isadigit{1}}{\isacharbraceright}{\kern0pt}\ \isaconst{lvnAr}\ {\isacharparenleft}{\kern0pt}\isaconst{lvnAnte}\ \isaconst{lvnKU}\ \isaconst{lvnKH}{\isacharparenright}{\kern0pt}\ {\isacharparenleft}{\kern0pt}\isaconst{sri{\isacharunderscore}{\kern0pt}tab{\isachardot}{\kern0pt}sgf{\isacharunderscore}{\kern0pt}gfix}\ {\isacharbraceleft}{\kern0pt}{\isadigit{1}}{\isadigit{0}}{\isacharcomma}{\kern0pt}\ {\isadigit{1}}{\isadigit{1}}{\isacharbraceright}{\kern0pt}\ \isaconst{lvnAr}{\isacharparenright}{\kern0pt}\ {\isacharparenleft}{\kern0pt}\isaconst{lvnB}\ \isavar{a}{\isacharparenright}{\kern0pt}{\isacharparenright}{\kern0pt}\ {\isasymemptyset}\ {\isacharparenleft}{\kern0pt}\isactrlbold {\isadigit{0}}\ \isactrlbold {\isacharequal}{\kern0pt}\ \isactrlbold n{\isadigit{1}}{\isacharparenright}{\kern0pt}}%
}%
\SNIP{SIGA-Paper-Statements:thm:lvn-goedel2-0}{%
\isakeywordONE{thm}\isamarkupfalse%
\ lvn{\isacharunderscore}{\kern0pt}goedel{\isadigit{2}}%
\isanewline%
}%
\SNIP{SIGA-Paper-Statements:thm:lvn-goedel2-1}{%
\isa{{\isasymnot}\ \isaconst{prf{\isacharunderscore}{\kern0pt}derives{\isachardot}{\kern0pt}entails}\ {\isacharparenleft}{\kern0pt}\isaconst{sri{\isacharunderscore}{\kern0pt}host{\isachardot}{\kern0pt}sri{\isacharunderscore}{\kern0pt}derives}\ {\isacharbraceleft}{\kern0pt}{\isadigit{1}}{\isadigit{0}}{\isacharcomma}{\kern0pt}\ {\isadigit{1}}{\isadigit{1}}{\isacharbraceright}{\kern0pt}\ \isaconst{lvnAr}\ {\isacharparenleft}{\kern0pt}\isaconst{lvnAnte}\ \isaconst{lvnKU}\ \isaconst{lvnKH}{\isacharparenright}{\kern0pt}\ {\isacharparenleft}{\kern0pt}\isaconst{sri{\isacharunderscore}{\kern0pt}tab{\isachardot}{\kern0pt}sgf{\isacharunderscore}{\kern0pt}gfix}\ {\isacharbraceleft}{\kern0pt}{\isadigit{1}}{\isadigit{0}}{\isacharcomma}{\kern0pt}\ {\isadigit{1}}{\isadigit{1}}{\isacharbraceright}{\kern0pt}\ \isaconst{lvnAr}{\isacharparenright}{\kern0pt}\ {\isacharparenleft}{\kern0pt}\isaconst{lvnB}\ \isavar{a}{\isacharparenright}{\kern0pt}{\isacharparenright}{\kern0pt}\ {\isasymemptyset}\ {\isacharparenleft}{\kern0pt}\isaconst{lvnCon}\ \isavar{a}{\isacharparenright}{\kern0pt}}%
}%
\SNIP{SIGA-Paper-Statements:thm:lvn-cross-0}{%
\isakeywordONE{thm}\isamarkupfalse%
\ lvn{\isacharunderscore}{\kern0pt}cross%
\isanewline%
}%
\SNIP{SIGA-Paper-Statements:thm:lvn-cross-1}{%
\isa{\isavar{a}\ {\isacharless}{\kern0pt}\ \isavar{b}\ {\isasymLongrightarrow}\ \isaconst{prf{\isacharunderscore}{\kern0pt}derives{\isachardot}{\kern0pt}entails}\ {\isacharparenleft}{\kern0pt}\isaconst{sri{\isacharunderscore}{\kern0pt}host{\isachardot}{\kern0pt}sri{\isacharunderscore}{\kern0pt}derives}\ {\isacharbraceleft}{\kern0pt}{\isadigit{1}}{\isadigit{0}}{\isacharcomma}{\kern0pt}\ {\isadigit{1}}{\isadigit{1}}{\isacharbraceright}{\kern0pt}\ \isaconst{lvnAr}\ {\isacharparenleft}{\kern0pt}\isaconst{lvnAnte}\ \isaconst{lvnKU}\ \isaconst{lvnKH}{\isacharparenright}{\kern0pt}\ {\isacharparenleft}{\kern0pt}\isaconst{sri{\isacharunderscore}{\kern0pt}tab{\isachardot}{\kern0pt}sgf{\isacharunderscore}{\kern0pt}gfix}\ {\isacharbraceleft}{\kern0pt}{\isadigit{1}}{\isadigit{0}}{\isacharcomma}{\kern0pt}\ {\isadigit{1}}{\isadigit{1}}{\isacharbraceright}{\kern0pt}\ \isaconst{lvnAr}{\isacharparenright}{\kern0pt}\ {\isacharparenleft}{\kern0pt}\isaconst{lvnB}\ \isavar{b}{\isacharparenright}{\kern0pt}{\isacharparenright}{\kern0pt}\ {\isasymemptyset}\ {\isacharparenleft}{\kern0pt}\isaconst{lvnCon}\ \isavar{a}{\isacharparenright}{\kern0pt}}%
}%
\SNIP{SIGA-Paper-Statements:thm:lvn-cross-not-0}{%
\isakeywordONE{thm}\isamarkupfalse%
\ lvn{\isacharunderscore}{\kern0pt}cross{\isacharunderscore}{\kern0pt}not%
\isanewline%
}%
\SNIP{SIGA-Paper-Statements:thm:lvn-cross-not-1}{%
\isa{\isavar{b}\ {\isasymle}\ \isavar{a}\ {\isasymLongrightarrow}\ {\isasymnot}\ \isaconst{prf{\isacharunderscore}{\kern0pt}derives{\isachardot}{\kern0pt}entails}\ {\isacharparenleft}{\kern0pt}\isaconst{sri{\isacharunderscore}{\kern0pt}host{\isachardot}{\kern0pt}sri{\isacharunderscore}{\kern0pt}derives}\ {\isacharbraceleft}{\kern0pt}{\isadigit{1}}{\isadigit{0}}{\isacharcomma}{\kern0pt}\ {\isadigit{1}}{\isadigit{1}}{\isacharbraceright}{\kern0pt}\ \isaconst{lvnAr}\ {\isacharparenleft}{\kern0pt}\isaconst{lvnAnte}\ \isaconst{lvnKU}\ \isaconst{lvnKH}{\isacharparenright}{\kern0pt}\ {\isacharparenleft}{\kern0pt}\isaconst{sri{\isacharunderscore}{\kern0pt}tab{\isachardot}{\kern0pt}sgf{\isacharunderscore}{\kern0pt}gfix}\ {\isacharbraceleft}{\kern0pt}{\isadigit{1}}{\isadigit{0}}{\isacharcomma}{\kern0pt}\ {\isadigit{1}}{\isadigit{1}}{\isacharbraceright}{\kern0pt}\ \isaconst{lvnAr}{\isacharparenright}{\kern0pt}\ {\isacharparenleft}{\kern0pt}\isaconst{lvnB}\ \isavar{b}{\isacharparenright}{\kern0pt}{\isacharparenright}{\kern0pt}\ {\isasymemptyset}\ {\isacharparenleft}{\kern0pt}\isaconst{lvnCon}\ \isavar{a}{\isacharparenright}{\kern0pt}}%
}%
\SNIP{SIGA-Paper-Statements:thm:lvn-cross-iff-0}{%
\isakeywordONE{thm}\isamarkupfalse%
\ lvn{\isacharunderscore}{\kern0pt}cross{\isacharunderscore}{\kern0pt}iff%
\isanewline%
}%
\SNIP{SIGA-Paper-Statements:thm:lvn-cross-iff-1}{%
\isa{\isaconst{prf{\isacharunderscore}{\kern0pt}derives{\isachardot}{\kern0pt}entails}\ {\isacharparenleft}{\kern0pt}\isaconst{sri{\isacharunderscore}{\kern0pt}host{\isachardot}{\kern0pt}sri{\isacharunderscore}{\kern0pt}derives}\ {\isacharbraceleft}{\kern0pt}{\isadigit{1}}{\isadigit{0}}{\isacharcomma}{\kern0pt}\ {\isadigit{1}}{\isadigit{1}}{\isacharbraceright}{\kern0pt}\ \isaconst{lvnAr}\ {\isacharparenleft}{\kern0pt}\isaconst{lvnAnte}\ \isaconst{lvnKU}\ \isaconst{lvnKH}{\isacharparenright}{\kern0pt}\ {\isacharparenleft}{\kern0pt}\isaconst{sri{\isacharunderscore}{\kern0pt}tab{\isachardot}{\kern0pt}sgf{\isacharunderscore}{\kern0pt}gfix}\ {\isacharbraceleft}{\kern0pt}{\isadigit{1}}{\isadigit{0}}{\isacharcomma}{\kern0pt}\ {\isadigit{1}}{\isadigit{1}}{\isacharbraceright}{\kern0pt}\ \isaconst{lvnAr}{\isacharparenright}{\kern0pt}\ {\isacharparenleft}{\kern0pt}\isaconst{lvnB}\ \isavar{b}{\isacharparenright}{\kern0pt}{\isacharparenright}{\kern0pt}\ {\isasymemptyset}\ {\isacharparenleft}{\kern0pt}\isaconst{lvnCon}\ \isavar{a}{\isacharparenright}{\kern0pt}\ {\isacharequal}{\kern0pt}\ {\isacharparenleft}{\kern0pt}\isavar{a}\ {\isacharless}{\kern0pt}\ \isavar{b}{\isacharparenright}{\kern0pt}}%
}%
\SNIP{SIGA-Paper-Statements:thm:lvn-cross-pair-0}{%
\isakeywordONE{thm}\isamarkupfalse%
\ lvn{\isacharunderscore}{\kern0pt}cross{\isacharunderscore}{\kern0pt}pair%
\isanewline%
}%
\SNIP{SIGA-Paper-Statements:thm:lvn-cross-pair-1}{%
\isa{\isavar{a}\ {\isacharless}{\kern0pt}\ \isavar{b}\ {\isasymLongrightarrow}\ \isaconst{prf{\isacharunderscore}{\kern0pt}derives{\isachardot}{\kern0pt}entails}\ {\isacharparenleft}{\kern0pt}\isaconst{sri{\isacharunderscore}{\kern0pt}host{\isachardot}{\kern0pt}sri{\isacharunderscore}{\kern0pt}derives}\ {\isacharbraceleft}{\kern0pt}{\isadigit{1}}{\isadigit{0}}{\isacharcomma}{\kern0pt}\ {\isadigit{1}}{\isadigit{1}}{\isacharbraceright}{\kern0pt}\ \isaconst{lvnAr}\ {\isacharparenleft}{\kern0pt}\isaconst{lvnAnte}\ \isaconst{lvnKU}\ \isaconst{lvnKH}{\isacharparenright}{\kern0pt}\ {\isacharparenleft}{\kern0pt}\isaconst{sri{\isacharunderscore}{\kern0pt}tab{\isachardot}{\kern0pt}sgf{\isacharunderscore}{\kern0pt}gfix}\ {\isacharbraceleft}{\kern0pt}{\isadigit{1}}{\isadigit{0}}{\isacharcomma}{\kern0pt}\ {\isadigit{1}}{\isadigit{1}}{\isacharbraceright}{\kern0pt}\ \isaconst{lvnAr}{\isacharparenright}{\kern0pt}\ {\isacharparenleft}{\kern0pt}\isaconst{lvnB}\ \isavar{b}{\isacharparenright}{\kern0pt}{\isacharparenright}{\kern0pt}\ {\isasymemptyset}\ {\isacharparenleft}{\kern0pt}\isaconst{lvnCon}\ \isavar{a}{\isacharparenright}{\kern0pt}\ {\isasymand}\ {\isasymnot}\ \isaconst{prf{\isacharunderscore}{\kern0pt}derives{\isachardot}{\kern0pt}entails}\ {\isacharparenleft}{\kern0pt}\isaconst{sri{\isacharunderscore}{\kern0pt}host{\isachardot}{\kern0pt}sri{\isacharunderscore}{\kern0pt}derives}\ {\isacharbraceleft}{\kern0pt}{\isadigit{1}}{\isadigit{0}}{\isacharcomma}{\kern0pt}\ {\isadigit{1}}{\isadigit{1}}{\isacharbraceright}{\kern0pt}\ \isaconst{lvnAr}\ {\isacharparenleft}{\kern0pt}\isaconst{lvnAnte}\ \isaconst{lvnKU}\ \isaconst{lvnKH}{\isacharparenright}{\kern0pt}\ {\isacharparenleft}{\kern0pt}\isaconst{sri{\isacharunderscore}{\kern0pt}tab{\isachardot}{\kern0pt}sgf{\isacharunderscore}{\kern0pt}gfix}\ {\isacharbraceleft}{\kern0pt}{\isadigit{1}}{\isadigit{0}}{\isacharcomma}{\kern0pt}\ {\isadigit{1}}{\isadigit{1}}{\isacharbraceright}{\kern0pt}\ \isaconst{lvnAr}{\isacharparenright}{\kern0pt}\ {\isacharparenleft}{\kern0pt}\isaconst{lvnB}\ \isavar{a}{\isacharparenright}{\kern0pt}{\isacharparenright}{\kern0pt}\ {\isasymemptyset}\ {\isacharparenleft}{\kern0pt}\isaconst{lvnCon}\ \isavar{a}{\isacharparenright}{\kern0pt}}%
}%
\SNIP{SIGA-Paper-Statements:thm:lvp-pair-0}{%
\isakeywordONE{thm}\isamarkupfalse%
\ lvp{\isacharunderscore}{\kern0pt}pair%
\isanewline%
}%
\SNIP{SIGA-Paper-Statements:thm:lvp-pair-1}{%
\isa{\isaconst{prf{\isacharunderscore}{\kern0pt}derives{\isachardot}{\kern0pt}entails}\ {\isacharparenleft}{\kern0pt}\isaconst{sri{\isacharunderscore}{\kern0pt}host{\isachardot}{\kern0pt}sri{\isacharunderscore}{\kern0pt}derives}\ {\isacharbraceleft}{\kern0pt}{\isadigit{1}}{\isadigit{0}}{\isacharcomma}{\kern0pt}\ {\isadigit{1}}{\isadigit{1}}{\isacharbraceright}{\kern0pt}\ \isaconst{lvnAr}\ {\isacharparenleft}{\kern0pt}\isaconst{lvnAnte}\ \isaconst{lvnKU}\ \isaconst{lvnKH}{\isacharparenright}{\kern0pt}\ {\isacharparenleft}{\kern0pt}\isaconst{sri{\isacharunderscore}{\kern0pt}tab{\isachardot}{\kern0pt}sgf{\isacharunderscore}{\kern0pt}gfix}\ {\isacharbraceleft}{\kern0pt}{\isadigit{1}}{\isadigit{0}}{\isacharcomma}{\kern0pt}\ {\isadigit{1}}{\isadigit{1}}{\isacharbraceright}{\kern0pt}\ \isaconst{lvnAr}{\isacharparenright}{\kern0pt}\ {\isacharparenleft}{\kern0pt}{\isasymlambda}{\isacharunderscore}{\kern0pt}\ {\isacharunderscore}{\kern0pt}{\isachardot}{\kern0pt}\ {\isacharbrackleft}{\kern0pt}{\isacharbrackright}{\kern0pt}{\isacharparenright}{\kern0pt}{\isacharparenright}{\kern0pt}\ {\isasymemptyset}\ {\isacharparenleft}{\kern0pt}\isaconst{lvnCon}\ \isavar{a}{\isacharparenright}{\kern0pt}\ {\isasymand}\ {\isasymnot}\ \isaconst{prf{\isacharunderscore}{\kern0pt}derives{\isachardot}{\kern0pt}entails}\ {\isacharparenleft}{\kern0pt}\isaconst{sri{\isacharunderscore}{\kern0pt}host{\isachardot}{\kern0pt}sri{\isacharunderscore}{\kern0pt}derives}\ {\isacharbraceleft}{\kern0pt}{\isadigit{1}}{\isadigit{0}}{\isacharcomma}{\kern0pt}\ {\isadigit{1}}{\isadigit{1}}{\isacharbraceright}{\kern0pt}\ \isaconst{lvnAr}\ {\isacharparenleft}{\kern0pt}\isaconst{lvnAnte}\ \isaconst{lvnKU}\ \isaconst{lvnKH}{\isacharparenright}{\kern0pt}\ {\isacharparenleft}{\kern0pt}\isaconst{sri{\isacharunderscore}{\kern0pt}tab{\isachardot}{\kern0pt}sgf{\isacharunderscore}{\kern0pt}gfix}\ {\isacharbraceleft}{\kern0pt}{\isadigit{1}}{\isadigit{0}}{\isacharcomma}{\kern0pt}\ {\isadigit{1}}{\isadigit{1}}{\isacharbraceright}{\kern0pt}\ \isaconst{lvnAr}{\isacharparenright}{\kern0pt}\ {\isacharparenleft}{\kern0pt}\isaconst{lvnB}\ \isavar{a}{\isacharparenright}{\kern0pt}{\isacharparenright}{\kern0pt}\ {\isasymemptyset}\ {\isacharparenleft}{\kern0pt}\isaconst{lvnCon}\ \isavar{a}{\isacharparenright}{\kern0pt}}%
}%
\SNIP{SIGA-Paper-Statements:thm:lvn-pair0-0}{%
\isakeywordONE{thm}\isamarkupfalse%
\ lvn{\isacharunderscore}{\kern0pt}pair{\isadigit{0}}%
\isanewline%
}%
\SNIP{SIGA-Paper-Statements:thm:lvn-pair0-1}{%
\isa{{\isasymforall}\isabound{Chk}{\isachardot}{\kern0pt}\ \isabound{Chk}\ {\isacharequal}{\kern0pt}\ \isaconst{drvChkIdxG}\ {\isacharparenleft}{\kern0pt}\isaconst{lvnL}\ {\isadigit{0}}{\isacharparenright}{\kern0pt}\ {\isasymlongrightarrow}\ \isaconst{prf{\isacharunderscore}{\kern0pt}derives{\isachardot}{\kern0pt}entails}\ {\isacharparenleft}{\kern0pt}\isaconst{sri{\isacharunderscore}{\kern0pt}host{\isachardot}{\kern0pt}sri{\isacharunderscore}{\kern0pt}derives}\ {\isacharbraceleft}{\kern0pt}{\isadigit{1}}{\isadigit{0}}{\isacharcomma}{\kern0pt}\ {\isadigit{1}}{\isadigit{1}}{\isacharbraceright}{\kern0pt}\ \isaconst{lvnAr}\ {\isacharparenleft}{\kern0pt}\isaconst{lvnAnte}\ \isaconst{lvnKU}\ \isaconst{lvnKH}{\isacharparenright}{\kern0pt}\ {\isacharparenleft}{\kern0pt}\isaconst{sri{\isacharunderscore}{\kern0pt}tab{\isachardot}{\kern0pt}sgf{\isacharunderscore}{\kern0pt}gfix}\ {\isacharbraceleft}{\kern0pt}{\isadigit{1}}{\isadigit{0}}{\isacharcomma}{\kern0pt}\ {\isadigit{1}}{\isadigit{1}}{\isacharbraceright}{\kern0pt}\ \isaconst{lvnAr}{\isacharparenright}{\kern0pt}\ {\isacharparenleft}{\kern0pt}{\isasymlambda}{\isacharunderscore}{\kern0pt}\ {\isacharunderscore}{\kern0pt}{\isachardot}{\kern0pt}\ {\isacharbrackleft}{\kern0pt}{\isacharbrackright}{\kern0pt}{\isacharparenright}{\kern0pt}{\isacharparenright}{\kern0pt}\ {\isasymemptyset}\ {\isacharparenleft}{\kern0pt}\isactrlbold A\ \isactrlbold {\isasymcdot}\ {\isacharparenleft}{\kern0pt}\isactrlbold {\isasymlambda}{\isacharparenleft}{\kern0pt}\isactrlbold {\isasymnot}\isaconst{iChkD}\ \isabound{Chk}\ \isactrlbold v\isactrlsub {\isadigit{0}}\ \isaconst{cEq{\isadigit{0}}{\isadigit{1}}}{\isacharparenright}{\kern0pt}{\isacharparenright}{\kern0pt}{\isacharparenright}{\kern0pt}\ {\isasymand}\ {\isasymnot}\ \isaconst{prf{\isacharunderscore}{\kern0pt}derives{\isachardot}{\kern0pt}entails}\ {\isacharparenleft}{\kern0pt}\isaconst{sri{\isacharunderscore}{\kern0pt}host{\isachardot}{\kern0pt}sri{\isacharunderscore}{\kern0pt}derives}\ {\isacharbraceleft}{\kern0pt}{\isadigit{1}}{\isadigit{0}}{\isacharcomma}{\kern0pt}\ {\isadigit{1}}{\isadigit{1}}{\isacharbraceright}{\kern0pt}\ \isaconst{lvnAr}\ {\isacharparenleft}{\kern0pt}\isaconst{lvnAnte}\ \isaconst{lvnKU}\ \isaconst{lvnKH}{\isacharparenright}{\kern0pt}\ {\isacharparenleft}{\kern0pt}\isaconst{sri{\isacharunderscore}{\kern0pt}tab{\isachardot}{\kern0pt}sgf{\isacharunderscore}{\kern0pt}gfix}\ {\isacharbraceleft}{\kern0pt}{\isadigit{1}}{\isadigit{0}}{\isacharcomma}{\kern0pt}\ {\isadigit{1}}{\isadigit{1}}{\isacharbraceright}{\kern0pt}\ \isaconst{lvnAr}{\isacharparenright}{\kern0pt}\ {\isacharparenleft}{\kern0pt}\isaconst{lvnB}\ {\isadigit{0}}{\isacharparenright}{\kern0pt}{\isacharparenright}{\kern0pt}\ {\isasymemptyset}\ {\isacharparenleft}{\kern0pt}\isactrlbold A\ \isactrlbold {\isasymcdot}\ {\isacharparenleft}{\kern0pt}\isactrlbold {\isasymlambda}{\isacharparenleft}{\kern0pt}\isactrlbold {\isasymnot}\isaconst{iChkD}\ \isabound{Chk}\ \isactrlbold v\isactrlsub {\isadigit{0}}\ \isaconst{cEq{\isadigit{0}}{\isadigit{1}}}{\isacharparenright}{\kern0pt}{\isacharparenright}{\kern0pt}{\isacharparenright}{\kern0pt}}%
}%
\SNIP{SIGA-Paper-Statements:thm:lvn-incl-le-0}{%
\isakeywordONE{thm}\isamarkupfalse%
\ lvn{\isacharunderscore}{\kern0pt}incl{\isacharunderscore}{\kern0pt}le%
\isanewline%
}%
\SNIP{SIGA-Paper-Statements:thm:lvn-incl-le-1}{%
\isa{\isavar{a}\ {\isasymle}\ \isavar{b}\ {\isasymLongrightarrow}\ {\isasymforall}\isabound{{\isasymGamma}}\ \isabound{c}{\isachardot}{\kern0pt}\ \isaconst{prf{\isacharunderscore}{\kern0pt}derives{\isachardot}{\kern0pt}entails}\ {\isacharparenleft}{\kern0pt}\isaconst{sri{\isacharunderscore}{\kern0pt}host{\isachardot}{\kern0pt}sri{\isacharunderscore}{\kern0pt}derives}\ {\isacharbraceleft}{\kern0pt}{\isadigit{1}}{\isadigit{0}}{\isacharcomma}{\kern0pt}\ {\isadigit{1}}{\isadigit{1}}{\isacharbraceright}{\kern0pt}\ \isaconst{lvnAr}\ {\isacharparenleft}{\kern0pt}\isaconst{lvnAnte}\ \isaconst{lvnKU}\ \isaconst{lvnKH}{\isacharparenright}{\kern0pt}\ {\isacharparenleft}{\kern0pt}\isaconst{sri{\isacharunderscore}{\kern0pt}tab{\isachardot}{\kern0pt}sgf{\isacharunderscore}{\kern0pt}gfix}\ {\isacharbraceleft}{\kern0pt}{\isadigit{1}}{\isadigit{0}}{\isacharcomma}{\kern0pt}\ {\isadigit{1}}{\isadigit{1}}{\isacharbraceright}{\kern0pt}\ \isaconst{lvnAr}{\isacharparenright}{\kern0pt}\ {\isacharparenleft}{\kern0pt}\isaconst{lvnB}\ \isavar{a}{\isacharparenright}{\kern0pt}{\isacharparenright}{\kern0pt}\ \isabound{{\isasymGamma}}\ \isabound{c}\ {\isasymlongrightarrow}\ \isaconst{prf{\isacharunderscore}{\kern0pt}derives{\isachardot}{\kern0pt}entails}\ {\isacharparenleft}{\kern0pt}\isaconst{sri{\isacharunderscore}{\kern0pt}host{\isachardot}{\kern0pt}sri{\isacharunderscore}{\kern0pt}derives}\ {\isacharbraceleft}{\kern0pt}{\isadigit{1}}{\isadigit{0}}{\isacharcomma}{\kern0pt}\ {\isadigit{1}}{\isadigit{1}}{\isacharbraceright}{\kern0pt}\ \isaconst{lvnAr}\ {\isacharparenleft}{\kern0pt}\isaconst{lvnAnte}\ \isaconst{lvnKU}\ \isaconst{lvnKH}{\isacharparenright}{\kern0pt}\ {\isacharparenleft}{\kern0pt}\isaconst{sri{\isacharunderscore}{\kern0pt}tab{\isachardot}{\kern0pt}sgf{\isacharunderscore}{\kern0pt}gfix}\ {\isacharbraceleft}{\kern0pt}{\isadigit{1}}{\isadigit{0}}{\isacharcomma}{\kern0pt}\ {\isadigit{1}}{\isadigit{1}}{\isacharbraceright}{\kern0pt}\ \isaconst{lvnAr}{\isacharparenright}{\kern0pt}\ {\isacharparenleft}{\kern0pt}\isaconst{lvnB}\ \isavar{b}{\isacharparenright}{\kern0pt}{\isacharparenright}{\kern0pt}\ \isabound{{\isasymGamma}}\ \isabound{c}}%
}%
\SNIP{SIGA-Paper-Statements:thm:lvn-incl-unres-0}{%
\isakeywordONE{thm}\isamarkupfalse%
\ lvn{\isacharunderscore}{\kern0pt}incl{\isacharunderscore}{\kern0pt}unres%
\isanewline%
}%
\SNIP{SIGA-Paper-Statements:thm:lvn-incl-unres-1}{%
\isa{{\isasymforall}\isabound{P}\ \isabound{{\isasymGamma}}\ \isabound{c}{\isachardot}{\kern0pt}\ \isaconst{sri{\isacharunderscore}{\kern0pt}host{\isachardot}{\kern0pt}sri{\isacharunderscore}{\kern0pt}derives}\ {\isacharbraceleft}{\kern0pt}{\isadigit{1}}{\isadigit{0}}{\isacharcomma}{\kern0pt}\ {\isadigit{1}}{\isadigit{1}}{\isacharbraceright}{\kern0pt}\ \isaconst{lvnAr}\ {\isacharparenleft}{\kern0pt}\isaconst{lvnAnte}\ \isaconst{lvnKU}\ \isaconst{lvnKH}{\isacharparenright}{\kern0pt}\ {\isacharparenleft}{\kern0pt}\isaconst{sri{\isacharunderscore}{\kern0pt}tab{\isachardot}{\kern0pt}sgf{\isacharunderscore}{\kern0pt}gfix}\ {\isacharbraceleft}{\kern0pt}{\isadigit{1}}{\isadigit{0}}{\isacharcomma}{\kern0pt}\ {\isadigit{1}}{\isadigit{1}}{\isacharbraceright}{\kern0pt}\ \isaconst{lvnAr}{\isacharparenright}{\kern0pt}\ {\isacharparenleft}{\kern0pt}\isaconst{lvnB}\ \isavar{a}{\isacharparenright}{\kern0pt}\ \isabound{P}\ \isabound{{\isasymGamma}}\ \isabound{c}\ {\isasymlongrightarrow}\ \isaconst{sri{\isacharunderscore}{\kern0pt}host{\isachardot}{\kern0pt}sri{\isacharunderscore}{\kern0pt}derives}\ {\isacharbraceleft}{\kern0pt}{\isadigit{1}}{\isadigit{0}}{\isacharcomma}{\kern0pt}\ {\isadigit{1}}{\isadigit{1}}{\isacharbraceright}{\kern0pt}\ \isaconst{lvnAr}\ {\isacharparenleft}{\kern0pt}\isaconst{lvnAnte}\ \isaconst{lvnKU}\ \isaconst{lvnKH}{\isacharparenright}{\kern0pt}\ {\isacharparenleft}{\kern0pt}\isaconst{sri{\isacharunderscore}{\kern0pt}tab{\isachardot}{\kern0pt}sgf{\isacharunderscore}{\kern0pt}gfix}\ {\isacharbraceleft}{\kern0pt}{\isadigit{1}}{\isadigit{0}}{\isacharcomma}{\kern0pt}\ {\isadigit{1}}{\isadigit{1}}{\isacharbraceright}{\kern0pt}\ \isaconst{lvnAr}{\isacharparenright}{\kern0pt}\ {\isacharparenleft}{\kern0pt}{\isasymlambda}{\isacharunderscore}{\kern0pt}\ {\isacharunderscore}{\kern0pt}{\isachardot}{\kern0pt}\ {\isacharbrackleft}{\kern0pt}{\isacharbrackright}{\kern0pt}{\isacharparenright}{\kern0pt}\ \isabound{P}\ \isabound{{\isasymGamma}}\ \isabound{c}}%
}%
\SNIP{SIGA-Paper-Statements:thm:c3xF-def-0}{%
\isakeywordONE{thm}\isamarkupfalse%
\ c{\isadigit{3}}xF{\isacharunderscore}{\kern0pt}def%
\isanewline%
}%
\SNIP{SIGA-Paper-Statements:thm:c3xF-def-1}{%
\isa{\isaconst{c{\isadigit{3}}xF}\ \isavar{k}\ \isavar{ts}\ \isavar{b}\ {\isasymequiv}\ \isaconst{app{\isacharunderscore}{\kern0pt}spine}\ {\isacharparenleft}{\kern0pt}\isaconst{trmOpr}\ \isavar{k}\ {\isadigit{0}}\ {\isacharbrackleft}{\kern0pt}{\isacharbrackright}{\kern0pt}{\isacharparenright}{\kern0pt}\ {\isacharparenleft}{\kern0pt}\isavar{ts}\ {\isacharat}{\kern0pt}\ {\isacharbrackleft}{\kern0pt}\isavar{b}{\isacharbrackright}{\kern0pt}{\isacharparenright}{\kern0pt}}%
}%
\SNIP{SIGA-Paper-Statements:thm:lvpCT-def-0}{%
\isakeywordONE{thm}\isamarkupfalse%
\ lvpCT{\isacharunderscore}{\kern0pt}def%
\isanewline%
}%
\SNIP{SIGA-Paper-Statements:thm:lvpCT-def-1}{%
\isa{\isaconst{lvpCT}\ \isavar{w}\ {\isasymequiv}\ \isaconst{bsubC}\ {\isacharparenleft}{\kern0pt}\isaconst{trNumC}\ \isavar{w}{\isacharparenright}{\kern0pt}\ {\isacharparenleft}{\kern0pt}\isactrlbold n{\isasymlbrace}\isaconst{lvw{\isacharunderscore}{\kern0pt}T{\isadigit{0}}}{\isasymrbrace}{\isacharparenright}{\kern0pt}}%
}%
\SNIP{SIGA-Paper-Statements:thm:lvw-GP-def-0}{%
\isakeywordONE{thm}\isamarkupfalse%
\ lvw{\isacharunderscore}{\kern0pt}GP{\isacharunderscore}{\kern0pt}def%
\isanewline%
}%
\SNIP{SIGA-Paper-Statements:thm:lvw-GP-def-1}{%
\isa{\isaconst{lvw{\isacharunderscore}{\kern0pt}GP}\ \isavar{w}\ \isavar{x}\ {\isasymequiv}\ \isaconst{trP}\ \isactrlbold {\isadigit{0}}\ {\isacharparenleft}{\kern0pt}\isaconst{mkAppS}\ {\isacharparenleft}{\kern0pt}\isaconst{lvpCT}\ \isavar{w}{\isacharparenright}{\kern0pt}\ {\isacharparenleft}{\kern0pt}\isaconst{trNumC}\ \isavar{x}{\isacharparenright}{\kern0pt}{\isacharparenright}{\kern0pt}\ {\isacharparenleft}{\kern0pt}\isactrlbold n\isaconst{Suc}\ {\isadigit{0}}{\isacharparenright}{\kern0pt}}%
}%
\SNIP{SIGA-Paper-Statements:thm:lvw-FI-def-0}{%
\isakeywordONE{thm}\isamarkupfalse%
\ lvw{\isacharunderscore}{\kern0pt}FI{\isacharunderscore}{\kern0pt}def%
\isanewline%
}%
\SNIP{SIGA-Paper-Statements:thm:lvw-FI-def-1}{%
\isa{\isaconst{lvw{\isacharunderscore}{\kern0pt}FI}\ \isavar{w}\ \isavar{x}\ {\isasymequiv}\ \isaconst{c{\isadigit{3}}xF}\ {\isadigit{1}}{\isadigit{0}}\ {\isacharbrackleft}{\kern0pt}\isavar{w}{\isacharcomma}{\kern0pt}\ \isavar{x}{\isacharbrackright}{\kern0pt}\ {\isacharparenleft}{\kern0pt}\isaconst{lvnTO}\ \isaconst{lvnKU}\ \isaconst{lvnKH}\ \isavar{w}\ \isactrlbold {\isasymcdot}\ \isaconst{lvw{\isacharunderscore}{\kern0pt}GP}\ \isavar{w}\ \isavar{x}{\isacharparenright}{\kern0pt}}%
}%
\SNIP{SIGA-Paper-Statements:thm:lvw-FO-def-0}{%
\isakeywordONE{thm}\isamarkupfalse%
\ lvw{\isacharunderscore}{\kern0pt}FO{\isacharunderscore}{\kern0pt}def%
\isanewline%
}%
\SNIP{SIGA-Paper-Statements:thm:lvw-FO-def-1}{%
\isa{\isaconst{lvw{\isacharunderscore}{\kern0pt}FO}\ \isavar{w}\ \isavar{x}\ {\isasymequiv}\ \isaconst{c{\isadigit{3}}xF}\ {\isadigit{1}}{\isadigit{0}}\ {\isacharbrackleft}{\kern0pt}\isavar{w}{\isacharcomma}{\kern0pt}\ \isaconst{lvw{\isacharunderscore}{\kern0pt}GP}\ \isavar{w}\ \isavar{x}{\isacharbrackright}{\kern0pt}\ {\isacharparenleft}{\kern0pt}\isaconst{lvnTO}\ \isaconst{lvnKU}\ \isaconst{lvnKH}\ \isavar{w}\ \isactrlbold {\isasymcdot}\ \isavar{x}{\isacharparenright}{\kern0pt}}%
}%
\SNIP{SIGA-Paper-Statements:thm:lvw-SinS-def-0}{%
\isakeywordONE{thm}\isamarkupfalse%
\ lvw{\isacharunderscore}{\kern0pt}SinS{\isacharunderscore}{\kern0pt}def%
\isanewline%
}%
\SNIP{SIGA-Paper-Statements:thm:lvw-SinS-def-1}{%
\isa{\isaconst{lvw{\isacharunderscore}{\kern0pt}SinS}\ {\isasymequiv}\ \isactrlbold A\ \isactrlbold {\isasymcdot}\ {\isacharparenleft}{\kern0pt}\isactrlbold {\isasymlambda}\isactrlbold A\ \isactrlbold {\isasymcdot}\ {\isacharparenleft}{\kern0pt}\isactrlbold {\isasymlambda}\isaconst{lvw{\isacharunderscore}{\kern0pt}FI}\ {\isacharparenleft}{\kern0pt}\isaconst{trmVar}\ {\isadigit{1}}{\isacharparenright}{\kern0pt}\ \isactrlbold v\isactrlsub {\isadigit{0}}{\isacharparenright}{\kern0pt}{\isacharparenright}{\kern0pt}}%
}%
\SNIP{SIGA-Paper-Statements:thm:lvw-SoutS-def-0}{%
\isakeywordONE{thm}\isamarkupfalse%
\ lvw{\isacharunderscore}{\kern0pt}SoutS{\isacharunderscore}{\kern0pt}def%
\isanewline%
}%
\SNIP{SIGA-Paper-Statements:thm:lvw-SoutS-def-1}{%
\isa{\isaconst{lvw{\isacharunderscore}{\kern0pt}SoutS}\ {\isasymequiv}\ \isactrlbold A\ \isactrlbold {\isasymcdot}\ {\isacharparenleft}{\kern0pt}\isactrlbold {\isasymlambda}\isactrlbold A\ \isactrlbold {\isasymcdot}\ {\isacharparenleft}{\kern0pt}\isactrlbold {\isasymlambda}\isaconst{lvw{\isacharunderscore}{\kern0pt}FO}\ {\isacharparenleft}{\kern0pt}\isaconst{trmVar}\ {\isadigit{1}}{\isacharparenright}{\kern0pt}\ \isactrlbold v\isactrlsub {\isadigit{0}}{\isacharparenright}{\kern0pt}{\isacharparenright}{\kern0pt}}%
}%
\SNIP{SIGA-Paper-Statements:thm:lvw-SinBS-def-0}{%
\isakeywordONE{thm}\isamarkupfalse%
\ lvw{\isacharunderscore}{\kern0pt}SinBS{\isacharunderscore}{\kern0pt}def%
\isanewline%
}%
\SNIP{SIGA-Paper-Statements:thm:lvw-SinBS-def-1}{%
\isa{\isaconst{lvw{\isacharunderscore}{\kern0pt}SinBS}\ \isavar{b}\ {\isasymequiv}\ \isactrlbold A\ \isactrlbold {\isasymcdot}\ {\isacharparenleft}{\kern0pt}\isactrlbold {\isasymlambda}{\isacharparenleft}{\kern0pt}\isaconst{sri{\isacharunderscore}{\kern0pt}ltR}\ \isactrlbold {\isasymcdot}\ \isactrlbold v\isactrlsub {\isadigit{0}}\ \isactrlbold {\isasymcdot}\ {\isacharparenleft}{\kern0pt}\isactrlbold n\isavar{b}{\isacharparenright}{\kern0pt}\ \isactrlbold {\isasymlongrightarrow}\ \isactrlbold A\ \isactrlbold {\isasymcdot}\ {\isacharparenleft}{\kern0pt}\isactrlbold {\isasymlambda}\isaconst{lvw{\isacharunderscore}{\kern0pt}FI}\ {\isacharparenleft}{\kern0pt}\isaconst{trmVar}\ {\isadigit{1}}{\isacharparenright}{\kern0pt}\ \isactrlbold v\isactrlsub {\isadigit{0}}{\isacharparenright}{\kern0pt}{\isacharparenright}{\kern0pt}{\isacharparenright}{\kern0pt}}%
}%
\SNIP{SIGA-Paper-Statements:thm:lvw-SoutBS-def-0}{%
\isakeywordONE{thm}\isamarkupfalse%
\ lvw{\isacharunderscore}{\kern0pt}SoutBS{\isacharunderscore}{\kern0pt}def%
\isanewline%
}%
\SNIP{SIGA-Paper-Statements:thm:lvw-SoutBS-def-1}{%
\isa{\isaconst{lvw{\isacharunderscore}{\kern0pt}SoutBS}\ \isavar{b}\ {\isasymequiv}\ \isactrlbold A\ \isactrlbold {\isasymcdot}\ {\isacharparenleft}{\kern0pt}\isactrlbold {\isasymlambda}{\isacharparenleft}{\kern0pt}\isaconst{sri{\isacharunderscore}{\kern0pt}ltR}\ \isactrlbold {\isasymcdot}\ \isactrlbold v\isactrlsub {\isadigit{0}}\ \isactrlbold {\isasymcdot}\ {\isacharparenleft}{\kern0pt}\isactrlbold n\isavar{b}{\isacharparenright}{\kern0pt}\ \isactrlbold {\isasymlongrightarrow}\ \isactrlbold A\ \isactrlbold {\isasymcdot}\ {\isacharparenleft}{\kern0pt}\isactrlbold {\isasymlambda}\isaconst{lvw{\isacharunderscore}{\kern0pt}FO}\ {\isacharparenleft}{\kern0pt}\isaconst{trmVar}\ {\isadigit{1}}{\isacharparenright}{\kern0pt}\ \isactrlbold v\isactrlsub {\isadigit{0}}{\isacharparenright}{\kern0pt}{\isacharparenright}{\kern0pt}{\isacharparenright}{\kern0pt}}%
}%
\SNIP{SIGA-Paper-Statements:thm:lvw-Sin-0}{%
\isakeywordONE{thm}\isamarkupfalse%
\ lvw{\isacharunderscore}{\kern0pt}Sin%
\isanewline%
}%
\SNIP{SIGA-Paper-Statements:thm:lvw-Sin-1}{%
\isa{\isaconst{wfcW}\ {\isacharparenleft}{\kern0pt}\isaconst{wftx}\ {\isacharbraceleft}{\kern0pt}{\isadigit{1}}{\isadigit{0}}{\isacharcomma}{\kern0pt}\ {\isadigit{1}}{\isadigit{1}}{\isacharbraceright}{\kern0pt}{\isacharparenright}{\kern0pt}\ \isavar{{\isasymGamma}}\ {\isasymLongrightarrow}\ \isaconst{prf{\isacharunderscore}{\kern0pt}derives{\isachardot}{\kern0pt}entails}\ {\isacharparenleft}{\kern0pt}\isaconst{sri{\isacharunderscore}{\kern0pt}host{\isachardot}{\kern0pt}sri{\isacharunderscore}{\kern0pt}derives}\ {\isacharbraceleft}{\kern0pt}{\isadigit{1}}{\isadigit{0}}{\isacharcomma}{\kern0pt}\ {\isadigit{1}}{\isadigit{1}}{\isacharbraceright}{\kern0pt}\ \isaconst{lvnAr}\ {\isacharparenleft}{\kern0pt}\isaconst{lvnAnte}\ \isaconst{lvnKU}\ \isaconst{lvnKH}{\isacharparenright}{\kern0pt}\ {\isacharparenleft}{\kern0pt}\isaconst{sri{\isacharunderscore}{\kern0pt}tab{\isachardot}{\kern0pt}sgf{\isacharunderscore}{\kern0pt}gfix}\ {\isacharbraceleft}{\kern0pt}{\isadigit{1}}{\isadigit{0}}{\isacharcomma}{\kern0pt}\ {\isadigit{1}}{\isadigit{1}}{\isacharbraceright}{\kern0pt}\ \isaconst{lvnAr}{\isacharparenright}{\kern0pt}\ {\isacharparenleft}{\kern0pt}{\isasymlambda}{\isacharunderscore}{\kern0pt}\ {\isacharunderscore}{\kern0pt}{\isachardot}{\kern0pt}\ {\isacharbrackleft}{\kern0pt}{\isacharbrackright}{\kern0pt}{\isacharparenright}{\kern0pt}{\isacharparenright}{\kern0pt}\ \isavar{{\isasymGamma}}\ \isaconst{lvw{\isacharunderscore}{\kern0pt}SinS}}%
}%
\SNIP{SIGA-Paper-Statements:thm:lvw-Sout-0}{%
\isakeywordONE{thm}\isamarkupfalse%
\ lvw{\isacharunderscore}{\kern0pt}Sout%
\isanewline%
}%
\SNIP{SIGA-Paper-Statements:thm:lvw-Sout-1}{%
\isa{\isaconst{wfcW}\ {\isacharparenleft}{\kern0pt}\isaconst{wftx}\ {\isacharbraceleft}{\kern0pt}{\isadigit{1}}{\isadigit{0}}{\isacharcomma}{\kern0pt}\ {\isadigit{1}}{\isadigit{1}}{\isacharbraceright}{\kern0pt}{\isacharparenright}{\kern0pt}\ \isavar{{\isasymGamma}}\ {\isasymLongrightarrow}\ \isaconst{prf{\isacharunderscore}{\kern0pt}derives{\isachardot}{\kern0pt}entails}\ {\isacharparenleft}{\kern0pt}\isaconst{sri{\isacharunderscore}{\kern0pt}host{\isachardot}{\kern0pt}sri{\isacharunderscore}{\kern0pt}derives}\ {\isacharbraceleft}{\kern0pt}{\isadigit{1}}{\isadigit{0}}{\isacharcomma}{\kern0pt}\ {\isadigit{1}}{\isadigit{1}}{\isacharbraceright}{\kern0pt}\ \isaconst{lvnAr}\ {\isacharparenleft}{\kern0pt}\isaconst{lvnAnte}\ \isaconst{lvnKU}\ \isaconst{lvnKH}{\isacharparenright}{\kern0pt}\ {\isacharparenleft}{\kern0pt}\isaconst{sri{\isacharunderscore}{\kern0pt}tab{\isachardot}{\kern0pt}sgf{\isacharunderscore}{\kern0pt}gfix}\ {\isacharbraceleft}{\kern0pt}{\isadigit{1}}{\isadigit{0}}{\isacharcomma}{\kern0pt}\ {\isadigit{1}}{\isadigit{1}}{\isacharbraceright}{\kern0pt}\ \isaconst{lvnAr}{\isacharparenright}{\kern0pt}\ {\isacharparenleft}{\kern0pt}{\isasymlambda}{\isacharunderscore}{\kern0pt}\ {\isacharunderscore}{\kern0pt}{\isachardot}{\kern0pt}\ {\isacharbrackleft}{\kern0pt}{\isacharbrackright}{\kern0pt}{\isacharparenright}{\kern0pt}{\isacharparenright}{\kern0pt}\ \isavar{{\isasymGamma}}\ \isaconst{lvw{\isacharunderscore}{\kern0pt}SoutS}}%
}%
\SNIP{SIGA-Paper-Statements:thm:lvw-SinB-0}{%
\isakeywordONE{thm}\isamarkupfalse%
\ lvw{\isacharunderscore}{\kern0pt}SinB%
\isanewline%
}%
\SNIP{SIGA-Paper-Statements:thm:lvw-SinB-1}{%
\isa{{\isasymlbrakk}\isaconst{lvnOK}\ \isavar{bd}\ \isavar{b}{\isacharsemicolon}{\kern0pt}\ \isaconst{wfcW}\ {\isacharparenleft}{\kern0pt}\isaconst{wftx}\ {\isacharbraceleft}{\kern0pt}{\isadigit{1}}{\isadigit{0}}{\isacharcomma}{\kern0pt}\ {\isadigit{1}}{\isadigit{1}}{\isacharbraceright}{\kern0pt}{\isacharparenright}{\kern0pt}\ \isavar{{\isasymGamma}}{\isasymrbrakk}\ {\isasymLongrightarrow}\ \isaconst{prf{\isacharunderscore}{\kern0pt}derives{\isachardot}{\kern0pt}entails}\ {\isacharparenleft}{\kern0pt}\isaconst{sri{\isacharunderscore}{\kern0pt}host{\isachardot}{\kern0pt}sri{\isacharunderscore}{\kern0pt}derives}\ {\isacharbraceleft}{\kern0pt}{\isadigit{1}}{\isadigit{0}}{\isacharcomma}{\kern0pt}\ {\isadigit{1}}{\isadigit{1}}{\isacharbraceright}{\kern0pt}\ \isaconst{lvnAr}\ {\isacharparenleft}{\kern0pt}\isaconst{lvnAnte}\ \isaconst{lvnKU}\ \isaconst{lvnKH}{\isacharparenright}{\kern0pt}\ {\isacharparenleft}{\kern0pt}\isaconst{sri{\isacharunderscore}{\kern0pt}tab{\isachardot}{\kern0pt}sgf{\isacharunderscore}{\kern0pt}gfix}\ {\isacharbraceleft}{\kern0pt}{\isadigit{1}}{\isadigit{0}}{\isacharcomma}{\kern0pt}\ {\isadigit{1}}{\isadigit{1}}{\isacharbraceright}{\kern0pt}\ \isaconst{lvnAr}{\isacharparenright}{\kern0pt}\ \isavar{bd}{\isacharparenright}{\kern0pt}\ \isavar{{\isasymGamma}}\ {\isacharparenleft}{\kern0pt}\isaconst{lvw{\isacharunderscore}{\kern0pt}SinBS}\ \isavar{b}{\isacharparenright}{\kern0pt}}%
}%
\SNIP{SIGA-Paper-Statements:thm:lvw-SoutB-0}{%
\isakeywordONE{thm}\isamarkupfalse%
\ lvw{\isacharunderscore}{\kern0pt}SoutB%
\isanewline%
}%
\SNIP{SIGA-Paper-Statements:thm:lvw-SoutB-1}{%
\isa{{\isasymlbrakk}\isaconst{lvnOK}\ \isavar{bd}\ \isavar{b}{\isacharsemicolon}{\kern0pt}\ \isaconst{wfcW}\ {\isacharparenleft}{\kern0pt}\isaconst{wftx}\ {\isacharbraceleft}{\kern0pt}{\isadigit{1}}{\isadigit{0}}{\isacharcomma}{\kern0pt}\ {\isadigit{1}}{\isadigit{1}}{\isacharbraceright}{\kern0pt}{\isacharparenright}{\kern0pt}\ \isavar{{\isasymGamma}}{\isasymrbrakk}\ {\isasymLongrightarrow}\ \isaconst{prf{\isacharunderscore}{\kern0pt}derives{\isachardot}{\kern0pt}entails}\ {\isacharparenleft}{\kern0pt}\isaconst{sri{\isacharunderscore}{\kern0pt}host{\isachardot}{\kern0pt}sri{\isacharunderscore}{\kern0pt}derives}\ {\isacharbraceleft}{\kern0pt}{\isadigit{1}}{\isadigit{0}}{\isacharcomma}{\kern0pt}\ {\isadigit{1}}{\isadigit{1}}{\isacharbraceright}{\kern0pt}\ \isaconst{lvnAr}\ {\isacharparenleft}{\kern0pt}\isaconst{lvnAnte}\ \isaconst{lvnKU}\ \isaconst{lvnKH}{\isacharparenright}{\kern0pt}\ {\isacharparenleft}{\kern0pt}\isaconst{sri{\isacharunderscore}{\kern0pt}tab{\isachardot}{\kern0pt}sgf{\isacharunderscore}{\kern0pt}gfix}\ {\isacharbraceleft}{\kern0pt}{\isadigit{1}}{\isadigit{0}}{\isacharcomma}{\kern0pt}\ {\isadigit{1}}{\isadigit{1}}{\isacharbraceright}{\kern0pt}\ \isaconst{lvnAr}{\isacharparenright}{\kern0pt}\ \isavar{bd}{\isacharparenright}{\kern0pt}\ \isavar{{\isasymGamma}}\ {\isacharparenleft}{\kern0pt}\isaconst{lvw{\isacharunderscore}{\kern0pt}SoutBS}\ \isavar{b}{\isacharparenright}{\kern0pt}}%
}%
\SNIP{SIGA-Paper-Statements:thm:lvw-SinB-B-0}{%
\isakeywordONE{thm}\isamarkupfalse%
\ lvw{\isacharunderscore}{\kern0pt}SinB{\isacharunderscore}{\kern0pt}B%
\isanewline%
}%
\SNIP{SIGA-Paper-Statements:thm:lvw-SinB-B-1}{%
\isa{{\isasymlbrakk}\isavar{b}\ {\isasymle}\ \isavar{c}{\isacharsemicolon}{\kern0pt}\ \isaconst{wfcW}\ {\isacharparenleft}{\kern0pt}\isaconst{wftx}\ {\isacharbraceleft}{\kern0pt}{\isadigit{1}}{\isadigit{0}}{\isacharcomma}{\kern0pt}\ {\isadigit{1}}{\isadigit{1}}{\isacharbraceright}{\kern0pt}{\isacharparenright}{\kern0pt}\ \isavar{{\isasymGamma}}{\isasymrbrakk}\ {\isasymLongrightarrow}\ \isaconst{prf{\isacharunderscore}{\kern0pt}derives{\isachardot}{\kern0pt}entails}\ {\isacharparenleft}{\kern0pt}\isaconst{sri{\isacharunderscore}{\kern0pt}host{\isachardot}{\kern0pt}sri{\isacharunderscore}{\kern0pt}derives}\ {\isacharbraceleft}{\kern0pt}{\isadigit{1}}{\isadigit{0}}{\isacharcomma}{\kern0pt}\ {\isadigit{1}}{\isadigit{1}}{\isacharbraceright}{\kern0pt}\ \isaconst{lvnAr}\ {\isacharparenleft}{\kern0pt}\isaconst{lvnAnte}\ \isaconst{lvnKU}\ \isaconst{lvnKH}{\isacharparenright}{\kern0pt}\ {\isacharparenleft}{\kern0pt}\isaconst{sri{\isacharunderscore}{\kern0pt}tab{\isachardot}{\kern0pt}sgf{\isacharunderscore}{\kern0pt}gfix}\ {\isacharbraceleft}{\kern0pt}{\isadigit{1}}{\isadigit{0}}{\isacharcomma}{\kern0pt}\ {\isadigit{1}}{\isadigit{1}}{\isacharbraceright}{\kern0pt}\ \isaconst{lvnAr}{\isacharparenright}{\kern0pt}\ {\isacharparenleft}{\kern0pt}\isaconst{lvnB}\ \isavar{c}{\isacharparenright}{\kern0pt}{\isacharparenright}{\kern0pt}\ \isavar{{\isasymGamma}}\ {\isacharparenleft}{\kern0pt}\isaconst{lvw{\isacharunderscore}{\kern0pt}SinBS}\ \isavar{b}{\isacharparenright}{\kern0pt}}%
}%
\SNIP{SIGA-Paper-Statements:thm:lvw-SoutB-B-0}{%
\isakeywordONE{thm}\isamarkupfalse%
\ lvw{\isacharunderscore}{\kern0pt}SoutB{\isacharunderscore}{\kern0pt}B%
\isanewline%
}%
\SNIP{SIGA-Paper-Statements:thm:lvw-SoutB-B-1}{%
\isa{{\isasymlbrakk}\isavar{b}\ {\isasymle}\ \isavar{c}{\isacharsemicolon}{\kern0pt}\ \isaconst{wfcW}\ {\isacharparenleft}{\kern0pt}\isaconst{wftx}\ {\isacharbraceleft}{\kern0pt}{\isadigit{1}}{\isadigit{0}}{\isacharcomma}{\kern0pt}\ {\isadigit{1}}{\isadigit{1}}{\isacharbraceright}{\kern0pt}{\isacharparenright}{\kern0pt}\ \isavar{{\isasymGamma}}{\isasymrbrakk}\ {\isasymLongrightarrow}\ \isaconst{prf{\isacharunderscore}{\kern0pt}derives{\isachardot}{\kern0pt}entails}\ {\isacharparenleft}{\kern0pt}\isaconst{sri{\isacharunderscore}{\kern0pt}host{\isachardot}{\kern0pt}sri{\isacharunderscore}{\kern0pt}derives}\ {\isacharbraceleft}{\kern0pt}{\isadigit{1}}{\isadigit{0}}{\isacharcomma}{\kern0pt}\ {\isadigit{1}}{\isadigit{1}}{\isacharbraceright}{\kern0pt}\ \isaconst{lvnAr}\ {\isacharparenleft}{\kern0pt}\isaconst{lvnAnte}\ \isaconst{lvnKU}\ \isaconst{lvnKH}{\isacharparenright}{\kern0pt}\ {\isacharparenleft}{\kern0pt}\isaconst{sri{\isacharunderscore}{\kern0pt}tab{\isachardot}{\kern0pt}sgf{\isacharunderscore}{\kern0pt}gfix}\ {\isacharbraceleft}{\kern0pt}{\isadigit{1}}{\isadigit{0}}{\isacharcomma}{\kern0pt}\ {\isadigit{1}}{\isadigit{1}}{\isacharbraceright}{\kern0pt}\ \isaconst{lvnAr}{\isacharparenright}{\kern0pt}\ {\isacharparenleft}{\kern0pt}\isaconst{lvnB}\ \isavar{c}{\isacharparenright}{\kern0pt}{\isacharparenright}{\kern0pt}\ \isavar{{\isasymGamma}}\ {\isacharparenleft}{\kern0pt}\isaconst{lvw{\isacharunderscore}{\kern0pt}SoutBS}\ \isavar{b}{\isacharparenright}{\kern0pt}}%
}%
\SNIP{SIGA-Paper-Statements:thm:lvw-SinB-0-0}{%
\isakeywordONE{thm}\isamarkupfalse%
\ lvw{\isacharunderscore}{\kern0pt}SinB{\isacharunderscore}{\kern0pt}{\isadigit{0}}%
\isanewline%
}%
\SNIP{SIGA-Paper-Statements:thm:lvw-SinB-0-1}{%
\isa{\isaconst{wfcW}\ {\isacharparenleft}{\kern0pt}\isaconst{wftx}\ {\isacharbraceleft}{\kern0pt}{\isadigit{1}}{\isadigit{0}}{\isacharcomma}{\kern0pt}\ {\isadigit{1}}{\isadigit{1}}{\isacharbraceright}{\kern0pt}{\isacharparenright}{\kern0pt}\ \isavar{{\isasymGamma}}\ {\isasymLongrightarrow}\ \isaconst{prf{\isacharunderscore}{\kern0pt}derives{\isachardot}{\kern0pt}entails}\ {\isacharparenleft}{\kern0pt}\isaconst{sri{\isacharunderscore}{\kern0pt}host{\isachardot}{\kern0pt}sri{\isacharunderscore}{\kern0pt}derives}\ {\isacharbraceleft}{\kern0pt}{\isadigit{1}}{\isadigit{0}}{\isacharcomma}{\kern0pt}\ {\isadigit{1}}{\isadigit{1}}{\isacharbraceright}{\kern0pt}\ \isaconst{lvnAr}\ {\isacharparenleft}{\kern0pt}\isaconst{lvnAnte}\ \isaconst{lvnKU}\ \isaconst{lvnKH}{\isacharparenright}{\kern0pt}\ {\isacharparenleft}{\kern0pt}\isaconst{sri{\isacharunderscore}{\kern0pt}tab{\isachardot}{\kern0pt}sgf{\isacharunderscore}{\kern0pt}gfix}\ {\isacharbraceleft}{\kern0pt}{\isadigit{1}}{\isadigit{0}}{\isacharcomma}{\kern0pt}\ {\isadigit{1}}{\isadigit{1}}{\isacharbraceright}{\kern0pt}\ \isaconst{lvnAr}{\isacharparenright}{\kern0pt}\ {\isacharparenleft}{\kern0pt}{\isasymlambda}{\isacharunderscore}{\kern0pt}\ {\isacharunderscore}{\kern0pt}{\isachardot}{\kern0pt}\ {\isacharbrackleft}{\kern0pt}{\isacharbrackright}{\kern0pt}{\isacharparenright}{\kern0pt}{\isacharparenright}{\kern0pt}\ \isavar{{\isasymGamma}}\ {\isacharparenleft}{\kern0pt}\isaconst{lvw{\isacharunderscore}{\kern0pt}SinBS}\ \isavar{b}{\isacharparenright}{\kern0pt}}%
}%
\SNIP{SIGA-Paper-Statements:thm:lvw-SoutB-0-0}{%
\isakeywordONE{thm}\isamarkupfalse%
\ lvw{\isacharunderscore}{\kern0pt}SoutB{\isacharunderscore}{\kern0pt}{\isadigit{0}}%
\isanewline%
}%
\SNIP{SIGA-Paper-Statements:thm:lvw-SoutB-0-1}{%
\isa{\isaconst{wfcW}\ {\isacharparenleft}{\kern0pt}\isaconst{wftx}\ {\isacharbraceleft}{\kern0pt}{\isadigit{1}}{\isadigit{0}}{\isacharcomma}{\kern0pt}\ {\isadigit{1}}{\isadigit{1}}{\isacharbraceright}{\kern0pt}{\isacharparenright}{\kern0pt}\ \isavar{{\isasymGamma}}\ {\isasymLongrightarrow}\ \isaconst{prf{\isacharunderscore}{\kern0pt}derives{\isachardot}{\kern0pt}entails}\ {\isacharparenleft}{\kern0pt}\isaconst{sri{\isacharunderscore}{\kern0pt}host{\isachardot}{\kern0pt}sri{\isacharunderscore}{\kern0pt}derives}\ {\isacharbraceleft}{\kern0pt}{\isadigit{1}}{\isadigit{0}}{\isacharcomma}{\kern0pt}\ {\isadigit{1}}{\isadigit{1}}{\isacharbraceright}{\kern0pt}\ \isaconst{lvnAr}\ {\isacharparenleft}{\kern0pt}\isaconst{lvnAnte}\ \isaconst{lvnKU}\ \isaconst{lvnKH}{\isacharparenright}{\kern0pt}\ {\isacharparenleft}{\kern0pt}\isaconst{sri{\isacharunderscore}{\kern0pt}tab{\isachardot}{\kern0pt}sgf{\isacharunderscore}{\kern0pt}gfix}\ {\isacharbraceleft}{\kern0pt}{\isadigit{1}}{\isadigit{0}}{\isacharcomma}{\kern0pt}\ {\isadigit{1}}{\isadigit{1}}{\isacharbraceright}{\kern0pt}\ \isaconst{lvnAr}{\isacharparenright}{\kern0pt}\ {\isacharparenleft}{\kern0pt}{\isasymlambda}{\isacharunderscore}{\kern0pt}\ {\isacharunderscore}{\kern0pt}{\isachardot}{\kern0pt}\ {\isacharbrackleft}{\kern0pt}{\isacharbrackright}{\kern0pt}{\isacharparenright}{\kern0pt}{\isacharparenright}{\kern0pt}\ \isavar{{\isasymGamma}}\ {\isacharparenleft}{\kern0pt}\isaconst{lvw{\isacharunderscore}{\kern0pt}SoutBS}\ \isavar{b}{\isacharparenright}{\kern0pt}}%
}%
\SNIP{SIGA-Paper-Statements:thm:lvbd-OK-iff-0}{%
\isakeywordONE{thm}\isamarkupfalse%
\ lvbd{\isacharunderscore}{\kern0pt}OK{\isacharunderscore}{\kern0pt}iff%
\isanewline%
}%
\SNIP{SIGA-Paper-Statements:thm:lvbd-OK-iff-1}{%
\isa{\isaconst{lvnOK}\ {\isacharparenleft}{\kern0pt}\isaconst{lvnB}\ \isavar{c}{\isacharparenright}{\kern0pt}\ \isavar{n}\ {\isacharequal}{\kern0pt}\ {\isacharparenleft}{\kern0pt}\isavar{n}\ {\isasymle}\ \isavar{c}{\isacharparenright}{\kern0pt}}%
}%
\SNIP{SIGA-Paper-Statements:thm:lvbd-not-OK-Suc-0}{%
\isakeywordONE{thm}\isamarkupfalse%
\ lvbd{\isacharunderscore}{\kern0pt}not{\isacharunderscore}{\kern0pt}OK{\isacharunderscore}{\kern0pt}Suc%
\isanewline%
}%
\SNIP{SIGA-Paper-Statements:thm:lvbd-not-OK-Suc-1}{%
\isa{{\isasymnot}\ \isaconst{lvnOK}\ {\isacharparenleft}{\kern0pt}\isaconst{lvnB}\ \isavar{a}{\isacharparenright}{\kern0pt}\ {\isacharparenleft}{\kern0pt}\isaconst{Suc}\ \isavar{a}{\isacharparenright}{\kern0pt}}%
}%
\SNIP{SIGA-Paper-Statements:thm:lvbd-SinB-of-S-0}{%
\isakeywordONE{thm}\isamarkupfalse%
\ lvbd{\isacharunderscore}{\kern0pt}SinB{\isacharunderscore}{\kern0pt}of{\isacharunderscore}{\kern0pt}S%
\isanewline%
}%
\SNIP{SIGA-Paper-Statements:thm:lvbd-SinB-of-S-1}{%
\isa{{\isasymlbrakk}\isaconst{wfcW}\ {\isacharparenleft}{\kern0pt}\isaconst{wftx}\ {\isacharbraceleft}{\kern0pt}{\isadigit{1}}{\isadigit{0}}{\isacharcomma}{\kern0pt}\ {\isadigit{1}}{\isadigit{1}}{\isacharbraceright}{\kern0pt}{\isacharparenright}{\kern0pt}\ \isavar{{\isasymGamma}}{\isacharsemicolon}{\kern0pt}\ \isaconst{prf{\isacharunderscore}{\kern0pt}derives{\isachardot}{\kern0pt}entails}\ {\isacharparenleft}{\kern0pt}\isaconst{sri{\isacharunderscore}{\kern0pt}host{\isachardot}{\kern0pt}sri{\isacharunderscore}{\kern0pt}derives}\ {\isacharbraceleft}{\kern0pt}{\isadigit{1}}{\isadigit{0}}{\isacharcomma}{\kern0pt}\ {\isadigit{1}}{\isadigit{1}}{\isacharbraceright}{\kern0pt}\ \isaconst{lvnAr}\ {\isacharparenleft}{\kern0pt}\isaconst{lvnAnte}\ \isaconst{lvnKU}\ \isaconst{lvnKH}{\isacharparenright}{\kern0pt}\ {\isacharparenleft}{\kern0pt}\isaconst{sri{\isacharunderscore}{\kern0pt}tab{\isachardot}{\kern0pt}sgf{\isacharunderscore}{\kern0pt}gfix}\ {\isacharbraceleft}{\kern0pt}{\isadigit{1}}{\isadigit{0}}{\isacharcomma}{\kern0pt}\ {\isadigit{1}}{\isadigit{1}}{\isacharbraceright}{\kern0pt}\ \isaconst{lvnAr}{\isacharparenright}{\kern0pt}\ \isavar{bd}{\isacharparenright}{\kern0pt}\ \isavar{{\isasymGamma}}\ \isaconst{lvw{\isacharunderscore}{\kern0pt}SinS}{\isasymrbrakk}\ {\isasymLongrightarrow}\ \isaconst{prf{\isacharunderscore}{\kern0pt}derives{\isachardot}{\kern0pt}entails}\ {\isacharparenleft}{\kern0pt}\isaconst{sri{\isacharunderscore}{\kern0pt}host{\isachardot}{\kern0pt}sri{\isacharunderscore}{\kern0pt}derives}\ {\isacharbraceleft}{\kern0pt}{\isadigit{1}}{\isadigit{0}}{\isacharcomma}{\kern0pt}\ {\isadigit{1}}{\isadigit{1}}{\isacharbraceright}{\kern0pt}\ \isaconst{lvnAr}\ {\isacharparenleft}{\kern0pt}\isaconst{lvnAnte}\ \isaconst{lvnKU}\ \isaconst{lvnKH}{\isacharparenright}{\kern0pt}\ {\isacharparenleft}{\kern0pt}\isaconst{sri{\isacharunderscore}{\kern0pt}tab{\isachardot}{\kern0pt}sgf{\isacharunderscore}{\kern0pt}gfix}\ {\isacharbraceleft}{\kern0pt}{\isadigit{1}}{\isadigit{0}}{\isacharcomma}{\kern0pt}\ {\isadigit{1}}{\isadigit{1}}{\isacharbraceright}{\kern0pt}\ \isaconst{lvnAr}{\isacharparenright}{\kern0pt}\ \isavar{bd}{\isacharparenright}{\kern0pt}\ \isavar{{\isasymGamma}}\ {\isacharparenleft}{\kern0pt}\isaconst{lvw{\isacharunderscore}{\kern0pt}SinBS}\ \isavar{b}{\isacharparenright}{\kern0pt}}%
}%
\SNIP{SIGA-Paper-Statements:thm:lvbd-SoutB-of-S-0}{%
\isakeywordONE{thm}\isamarkupfalse%
\ lvbd{\isacharunderscore}{\kern0pt}SoutB{\isacharunderscore}{\kern0pt}of{\isacharunderscore}{\kern0pt}S%
\isanewline%
}%
\SNIP{SIGA-Paper-Statements:thm:lvbd-SoutB-of-S-1}{%
\isa{{\isasymlbrakk}\isaconst{wfcW}\ {\isacharparenleft}{\kern0pt}\isaconst{wftx}\ {\isacharbraceleft}{\kern0pt}{\isadigit{1}}{\isadigit{0}}{\isacharcomma}{\kern0pt}\ {\isadigit{1}}{\isadigit{1}}{\isacharbraceright}{\kern0pt}{\isacharparenright}{\kern0pt}\ \isavar{{\isasymGamma}}{\isacharsemicolon}{\kern0pt}\ \isaconst{prf{\isacharunderscore}{\kern0pt}derives{\isachardot}{\kern0pt}entails}\ {\isacharparenleft}{\kern0pt}\isaconst{sri{\isacharunderscore}{\kern0pt}host{\isachardot}{\kern0pt}sri{\isacharunderscore}{\kern0pt}derives}\ {\isacharbraceleft}{\kern0pt}{\isadigit{1}}{\isadigit{0}}{\isacharcomma}{\kern0pt}\ {\isadigit{1}}{\isadigit{1}}{\isacharbraceright}{\kern0pt}\ \isaconst{lvnAr}\ {\isacharparenleft}{\kern0pt}\isaconst{lvnAnte}\ \isaconst{lvnKU}\ \isaconst{lvnKH}{\isacharparenright}{\kern0pt}\ {\isacharparenleft}{\kern0pt}\isaconst{sri{\isacharunderscore}{\kern0pt}tab{\isachardot}{\kern0pt}sgf{\isacharunderscore}{\kern0pt}gfix}\ {\isacharbraceleft}{\kern0pt}{\isadigit{1}}{\isadigit{0}}{\isacharcomma}{\kern0pt}\ {\isadigit{1}}{\isadigit{1}}{\isacharbraceright}{\kern0pt}\ \isaconst{lvnAr}{\isacharparenright}{\kern0pt}\ \isavar{bd}{\isacharparenright}{\kern0pt}\ \isavar{{\isasymGamma}}\ \isaconst{lvw{\isacharunderscore}{\kern0pt}SoutS}{\isasymrbrakk}\ {\isasymLongrightarrow}\ \isaconst{prf{\isacharunderscore}{\kern0pt}derives{\isachardot}{\kern0pt}entails}\ {\isacharparenleft}{\kern0pt}\isaconst{sri{\isacharunderscore}{\kern0pt}host{\isachardot}{\kern0pt}sri{\isacharunderscore}{\kern0pt}derives}\ {\isacharbraceleft}{\kern0pt}{\isadigit{1}}{\isadigit{0}}{\isacharcomma}{\kern0pt}\ {\isadigit{1}}{\isadigit{1}}{\isacharbraceright}{\kern0pt}\ \isaconst{lvnAr}\ {\isacharparenleft}{\kern0pt}\isaconst{lvnAnte}\ \isaconst{lvnKU}\ \isaconst{lvnKH}{\isacharparenright}{\kern0pt}\ {\isacharparenleft}{\kern0pt}\isaconst{sri{\isacharunderscore}{\kern0pt}tab{\isachardot}{\kern0pt}sgf{\isacharunderscore}{\kern0pt}gfix}\ {\isacharbraceleft}{\kern0pt}{\isadigit{1}}{\isadigit{0}}{\isacharcomma}{\kern0pt}\ {\isadigit{1}}{\isadigit{1}}{\isacharbraceright}{\kern0pt}\ \isaconst{lvnAr}{\isacharparenright}{\kern0pt}\ \isavar{bd}{\isacharparenright}{\kern0pt}\ \isavar{{\isasymGamma}}\ {\isacharparenleft}{\kern0pt}\isaconst{lvw{\isacharunderscore}{\kern0pt}SoutBS}\ \isavar{b}{\isacharparenright}{\kern0pt}}%
}%
\SNIP{SIGA-Paper-Statements:context:sri-tab+2-0}{%
\isakeywordONE{context}\isamarkupfalse%
\ sri{\isacharunderscore}{\kern0pt}tab%
}%
\SNIP{SIGA-Paper-Statements:thm:sdt-gfixRI-0}{%
\isakeywordONE{thm}\isamarkupfalse%
\ sdt{\isacharunderscore}{\kern0pt}gfixRI%
\isanewline%
}%
\SNIP{SIGA-Paper-Statements:thm:sdt-gfixRI-1}{%
\isa{{\isasymlbrakk}\isaconst{sgf{\isacharunderscore}{\kern0pt}posR}\ {\isadigit{1}}\ \isavar{{\isasymPhi}}{\isacharsemicolon}{\kern0pt}\ \isavar{P}\ {\isasymC}{\isasymlbrakk}\isavar{{\isasymGamma}}\ {\isasymturnstile}\ \isaconst{sgf{\isacharunderscore}{\kern0pt}Gfix}\ \isavar{{\isasymPhi}}\ \isactrlbold {\isasymcdot}\ \isavar{x}{\isasymrbrakk}{\isacharsemicolon}{\kern0pt}\ \isavar{P}\ {\isasymC}{\isasymlbrakk}\isaconst{trmVar}\ \isavar{i}\ \isactrlbold N\ {\isasymtriangleright}\ \isaconst{bsub}\ {\isacharparenleft}{\kern0pt}\isaconst{trmVar}\ \isavar{i}{\isacharparenright}{\kern0pt}\ {\isacharparenleft}{\kern0pt}\isaconst{sgf{\isacharunderscore}{\kern0pt}asub}\ {\isacharparenleft}{\kern0pt}\isactrlbold {\isasymlambda}\isavar{c}{\isacharparenright}{\kern0pt}\ \isavar{{\isasymPhi}}{\isacharparenright}{\kern0pt}\ {\isasymtriangleright}\ \isavar{{\isasymGamma}}\ {\isasymturnstile}\ \isaconst{bsub}\ {\isacharparenleft}{\kern0pt}\isaconst{trmVar}\ \isavar{i}{\isacharparenright}{\kern0pt}\ \isavar{c}{\isasymrbrakk}{\isacharsemicolon}{\kern0pt}\ \isavar{P}\ {\isasymC}{\isasymlbrakk}\isavar{{\isasymGamma}}\ {\isasymturnstile}\ \isavar{x}\ \isactrlbold N{\isasymrbrakk}{\isacharsemicolon}{\kern0pt}\ \isaconst{wftx}\ \isafree{E}\ \isavar{{\isasymPhi}}{\isacharsemicolon}{\kern0pt}\ \isaconst{wftx}\ \isafree{E}\ \isavar{c}{\isacharsemicolon}{\kern0pt}\ {\isasymnot}\ \isaconst{free}\ \isavar{i}\ \isavar{{\isasymGamma}}{\isacharsemicolon}{\kern0pt}\ {\isasymnot}\ \isaconst{free}\ \isavar{i}\ {\isacharparenleft}{\kern0pt}\isactrlbold {\isasymlambda}\isavar{c}{\isacharparenright}{\kern0pt}{\isacharsemicolon}{\kern0pt}\ {\isasymnot}\ \isaconst{free}\ \isavar{i}\ {\isacharparenleft}{\kern0pt}\isactrlbold {\isasymlambda}{\isacharparenleft}{\kern0pt}\isactrlbold {\isasymlambda}\isavar{{\isasymPhi}}{\isacharparenright}{\kern0pt}{\isacharparenright}{\kern0pt}{\isasymrbrakk}\ {\isasymLongrightarrow}\ \isaconst{sdt{\isacharunderscore}{\kern0pt}gfixR}\ \isavar{P}\ \isavar{{\isasymGamma}}\ {\isacharparenleft}{\kern0pt}\isaconst{bsub}\ \isavar{x}\ \isavar{c}{\isacharparenright}{\kern0pt}}%
}%
\SNIP{SIGA-Paper-Statements:thm:sgf-pos-noRI-iff-0}{%
\isakeywordONE{thm}\isamarkupfalse%
\ sgf{\isacharunderscore}{\kern0pt}pos{\isacharunderscore}{\kern0pt}noRI{\isacharunderscore}{\kern0pt}iff%
\isanewline%
}%
\SNIP{SIGA-Paper-Statements:thm:sgf-pos-noRI-iff-1}{%
\isa{\isaconst{sgf{\isacharunderscore}{\kern0pt}posR}\ \isavar{k}\ \isavar{t}\ {\isacharequal}{\kern0pt}\ \isaconst{sgf{\isacharunderscore}{\kern0pt}iga{\isacharunderscore}{\kern0pt}pos}\ \isavar{k}\ \isavar{t}}%
}%
\SNIP{SIGA-Paper-Statements:thm:sdt-decided-def-0}{%
\isakeywordONE{thm}\isamarkupfalse%
\ sdt{\isacharunderscore}{\kern0pt}decided{\isacharunderscore}{\kern0pt}def%
\isanewline%
}%
\SNIP{SIGA-Paper-Statements:thm:sdt-decided-def-1}{%
\isa{\isaconst{sdt{\isacharunderscore}{\kern0pt}decided}\ \isavar{ent}\ {\isacharequal}{\kern0pt}\ {\isacharparenleft}{\kern0pt}{\isasymforall}\isabound{k}\ \isabound{{\isasymGamma}}\ \isabound{ts}{\isachardot}{\kern0pt}\ \isabound{k}\ {\isasymin}\ \isafree{E}\ {\isasymlongrightarrow}\ \isaconst{length}\ \isabound{ts}\ {\isacharequal}{\kern0pt}\ \isafree{ar}\ \isabound{k}\ {\isasymlongrightarrow}\ {\isacharparenleft}{\kern0pt}{\isasymforall}\isabound{t}{\isasymin}\isaconst{set}\ \isabound{ts}{\isachardot}{\kern0pt}\ \isavar{ent}\ \isabound{{\isasymGamma}}\ {\isacharparenleft}{\kern0pt}\isabound{t}\ \isactrlbold N{\isacharparenright}{\kern0pt}{\isacharparenright}{\kern0pt}\ {\isasymlongrightarrow}\ \isavar{ent}\ \isabound{{\isasymGamma}}\ {\isacharparenleft}{\kern0pt}\isafree{ante}\ \isabound{k}\ \isabound{ts}\ \isactrlbold B{\isacharparenright}{\kern0pt}{\isacharparenright}{\kern0pt}}%
}%
\SNIP{SIGA-Paper-Statements:thm:sdt-decidedW-def-0}{%
\isakeywordONE{thm}\isamarkupfalse%
\ sdt{\isacharunderscore}{\kern0pt}decidedW{\isacharunderscore}{\kern0pt}def%
\isanewline%
}%
\SNIP{SIGA-Paper-Statements:thm:sdt-decidedW-def-1}{%
\isa{\isaconst{sdt{\isacharunderscore}{\kern0pt}decidedW}\ \isavar{ent}\ {\isacharequal}{\kern0pt}\ {\isacharparenleft}{\kern0pt}{\isasymforall}\isabound{k}\ \isabound{{\isasymGamma}}\ \isabound{ts}{\isachardot}{\kern0pt}\ \isabound{k}\ {\isasymin}\ \isafree{E}\ {\isasymlongrightarrow}\ \isaconst{length}\ \isabound{ts}\ {\isacharequal}{\kern0pt}\ \isafree{ar}\ \isabound{k}\ {\isasymlongrightarrow}\ \isaconst{wfc}\ \isabound{{\isasymGamma}}\ {\isasymlongrightarrow}\ {\isacharparenleft}{\kern0pt}{\isasymforall}\isabound{t}{\isasymin}\isaconst{set}\ \isabound{ts}{\isachardot}{\kern0pt}\ \isavar{ent}\ \isabound{{\isasymGamma}}\ {\isacharparenleft}{\kern0pt}\isabound{t}\ \isactrlbold N{\isacharparenright}{\kern0pt}{\isacharparenright}{\kern0pt}\ {\isasymlongrightarrow}\ \isavar{ent}\ \isabound{{\isasymGamma}}\ {\isacharparenleft}{\kern0pt}\isafree{ante}\ \isabound{k}\ \isabound{ts}\ \isactrlbold B{\isacharparenright}{\kern0pt}{\isacharparenright}{\kern0pt}}%
}%
\SNIP{SIGA-Paper-Statements:thm:sdt-tab-def-0}{%
\isakeywordONE{thm}\isamarkupfalse%
\ sdt{\isacharunderscore}{\kern0pt}tab{\isacharunderscore}{\kern0pt}def%
\isanewline%
}%
\SNIP{SIGA-Paper-Statements:thm:sdt-tab-def-1}{%
\isa{\isaconst{sdt{\isacharunderscore}{\kern0pt}tab}\ \isavar{slt}\ \isavar{sR}\ \isavar{E}\ \isavar{ar}\ \isavar{lv}\ \isavar{ante}\ {\isasymequiv}\ \isaconst{sri{\isacharunderscore}{\kern0pt}tab}\ \isavar{slt}\ \isavar{sR}\ \isavar{E}\ \isavar{ar}\ \isavar{lv}\ \isavar{ante}\ {\isasymand}\ \isaconst{sdt{\isacharunderscore}{\kern0pt}tab{\isacharunderscore}{\kern0pt}axioms}\ \isavar{E}\ \isavar{ar}\ \isavar{ante}}%
}%
\SNIP{SIGA-Paper-Statements:thm:sdt-tab-axioms-def-0}{%
\isakeywordONE{thm}\isamarkupfalse%
\ sdt{\isacharunderscore}{\kern0pt}tab{\isacharunderscore}{\kern0pt}axioms{\isacharunderscore}{\kern0pt}def%
\isanewline%
}%
\SNIP{SIGA-Paper-Statements:thm:sdt-tab-axioms-def-1}{%
\isa{\isaconst{sdt{\isacharunderscore}{\kern0pt}tab{\isacharunderscore}{\kern0pt}axioms}\ \isavar{E}\ \isavar{ar}\ \isavar{ante}\ {\isasymequiv}\ {\isasymforall}\isabound{k}\ \isabound{ts}{\isachardot}{\kern0pt}\ \isabound{k}\ {\isasymin}\ \isavar{E}\ {\isasymlongrightarrow}\ \isaconst{length}\ \isabound{ts}\ {\isacharequal}{\kern0pt}\ \isavar{ar}\ \isabound{k}\ {\isasymlongrightarrow}\ {\isacharparenleft}{\kern0pt}{\isasymforall}\isabound{t}{\isasymin}\isaconst{set}\ \isabound{ts}{\isachardot}{\kern0pt}\ \isaconst{gigc{\isachardot}{\kern0pt}wft}\ \isabound{t}{\isacharparenright}{\kern0pt}\ {\isasymlongrightarrow}\ \isaconst{gigc{\isachardot}{\kern0pt}wft}\ {\isacharparenleft}{\kern0pt}\isavar{ante}\ \isabound{k}\ \isabound{ts}{\isacharparenright}{\kern0pt}}%
}%
\SNIP{SIGA-Paper-Statements:thm:sdt-hostR-def-0}{%
\isakeywordONE{thm}\isamarkupfalse%
\ sdt{\isacharunderscore}{\kern0pt}hostR{\isacharunderscore}{\kern0pt}def%
\isanewline%
}%
\SNIP{SIGA-Paper-Statements:thm:sdt-hostR-def-1}{%
\isa{\isaconst{sdt{\isacharunderscore}{\kern0pt}hostR}\ \isavar{slt}\ \isavar{sR}\ \isavar{E}\ \isavar{ar}\ \isavar{lv}\ \isavar{ante}\ {\isasymequiv}\ \isaconst{sdt{\isacharunderscore}{\kern0pt}tab}\ \isavar{slt}\ \isavar{sR}\ \isavar{E}\ \isavar{ar}\ \isavar{lv}\ \isavar{ante}}%
}%
\SNIP{SIGA-Paper-Statements:context:rga+21-0}{%
\isakeywordONE{context}\isamarkupfalse%
\ rga%
}%
\SNIP{SIGA-Paper-Statements:thm:sdt-embedR-iga-lang-0}{%
\isakeywordONE{thm}\isamarkupfalse%
\ sdt{\isacharunderscore}{\kern0pt}embedR{\isacharunderscore}{\kern0pt}iga{\isacharunderscore}{\kern0pt}lang%
\isanewline%
}%
\SNIP{SIGA-Paper-Statements:thm:sdt-embedR-iga-lang-1}{%
\isa{{\isasymlbrakk}\isaconst{sdt{\isacharunderscore}{\kern0pt}tab}\ \isavar{slt}\ \isavar{sR}\ \isavar{E}\ \isavar{ar}\ \isavar{lv}\ \isavar{ante}{\isacharsemicolon}{\kern0pt}\ \isaconst{sri{\isacharunderscore}{\kern0pt}tab{\isachardot}{\kern0pt}sdt{\isacharunderscore}{\kern0pt}decided}\ \isavar{E}\ \isavar{ar}\ \isavar{ante}\ {\isacharparenleft}{\kern0pt}\isaconst{prf{\isacharunderscore}{\kern0pt}derives{\isachardot}{\kern0pt}entails}\ \isaconst{gi{\isachardot}{\kern0pt}derives}{\isacharparenright}{\kern0pt}{\isacharsemicolon}{\kern0pt}\ \isaconst{prf{\isacharunderscore}{\kern0pt}derives{\isachardot}{\kern0pt}entails}\ {\isacharparenleft}{\kern0pt}\isaconst{sri{\isacharunderscore}{\kern0pt}host{\isachardot}{\kern0pt}sri{\isacharunderscore}{\kern0pt}derives}\ \isavar{E}\ \isavar{ar}\ \isavar{ante}\ {\isacharparenleft}{\kern0pt}\isaconst{sri{\isacharunderscore}{\kern0pt}tab{\isachardot}{\kern0pt}sdt{\isacharunderscore}{\kern0pt}gfixR}\ \isavar{E}{\isacharparenright}{\kern0pt}\ \isavar{bnd}{\isacharparenright}{\kern0pt}\ \isavar{{\isasymGamma}}\ \isavar{c}{\isacharsemicolon}{\kern0pt}\ \isaconst{wfc}\ \isavar{{\isasymGamma}}{\isacharsemicolon}{\kern0pt}\ \isaconst{wft}\ \isavar{c}{\isasymrbrakk}\ {\isasymLongrightarrow}\ \isaconst{prf{\isacharunderscore}{\kern0pt}derives{\isachardot}{\kern0pt}entails}\ \isaconst{gi{\isachardot}{\kern0pt}derives}\ \isavar{{\isasymGamma}}\ \isavar{c}}%
}%
\SNIP{SIGA-Paper-Statements:thm:sdt-iga-incl-tabR-0}{%
\isakeywordONE{thm}\isamarkupfalse%
\ sdt{\isacharunderscore}{\kern0pt}iga{\isacharunderscore}{\kern0pt}incl{\isacharunderscore}{\kern0pt}tabR%
\isanewline%
}%
\SNIP{SIGA-Paper-Statements:thm:sdt-iga-incl-tabR-1}{%
\isa{{\isasymlbrakk}\isaconst{sdt{\isacharunderscore}{\kern0pt}tab}\ \isavar{slt}\ \isavar{sR}\ \isavar{E}\ \isavar{ar}\ \isavar{lv}\ \isavar{ante}{\isacharsemicolon}{\kern0pt}\ \isaconst{prf{\isacharunderscore}{\kern0pt}derives{\isachardot}{\kern0pt}entails}\ \isaconst{gi{\isachardot}{\kern0pt}derives}\ \isavar{{\isasymGamma}}\ \isavar{c}{\isasymrbrakk}\ {\isasymLongrightarrow}\ \isaconst{prf{\isacharunderscore}{\kern0pt}derives{\isachardot}{\kern0pt}entails}\ {\isacharparenleft}{\kern0pt}\isaconst{sri{\isacharunderscore}{\kern0pt}host{\isachardot}{\kern0pt}sri{\isacharunderscore}{\kern0pt}derives}\ \isavar{E}\ \isavar{ar}\ \isavar{ante}\ {\isacharparenleft}{\kern0pt}\isaconst{sri{\isacharunderscore}{\kern0pt}tab{\isachardot}{\kern0pt}sdt{\isacharunderscore}{\kern0pt}gfixR}\ \isavar{E}{\isacharparenright}{\kern0pt}\ \isavar{bnd}{\isacharparenright}{\kern0pt}\ \isavar{{\isasymGamma}}\ \isavar{c}}%
}%
\SNIP{SIGA-Paper-Statements:thm:sdt-iga-eqR-0}{%
\isakeywordONE{thm}\isamarkupfalse%
\ sdt{\isacharunderscore}{\kern0pt}iga{\isacharunderscore}{\kern0pt}eqR%
\isanewline%
}%
\SNIP{SIGA-Paper-Statements:thm:sdt-iga-eqR-1}{%
\isa{{\isasymlbrakk}\isaconst{sdt{\isacharunderscore}{\kern0pt}tab}\ \isavar{slt}\ \isavar{sR}\ \isavar{E}\ \isavar{ar}\ \isavar{lv}\ \isavar{ante}{\isacharsemicolon}{\kern0pt}\ \isaconst{sri{\isacharunderscore}{\kern0pt}tab{\isachardot}{\kern0pt}sdt{\isacharunderscore}{\kern0pt}decided}\ \isavar{E}\ \isavar{ar}\ \isavar{ante}\ {\isacharparenleft}{\kern0pt}\isaconst{prf{\isacharunderscore}{\kern0pt}derives{\isachardot}{\kern0pt}entails}\ \isaconst{gi{\isachardot}{\kern0pt}derives}{\isacharparenright}{\kern0pt}{\isacharsemicolon}{\kern0pt}\ \isaconst{wfc}\ \isavar{{\isasymGamma}}{\isacharsemicolon}{\kern0pt}\ \isaconst{wft}\ \isavar{c}{\isasymrbrakk}\ {\isasymLongrightarrow}\ \isaconst{prf{\isacharunderscore}{\kern0pt}derives{\isachardot}{\kern0pt}entails}\ {\isacharparenleft}{\kern0pt}\isaconst{sri{\isacharunderscore}{\kern0pt}host{\isachardot}{\kern0pt}sri{\isacharunderscore}{\kern0pt}derives}\ \isavar{E}\ \isavar{ar}\ \isavar{ante}\ {\isacharparenleft}{\kern0pt}\isaconst{sri{\isacharunderscore}{\kern0pt}tab{\isachardot}{\kern0pt}sdt{\isacharunderscore}{\kern0pt}gfixR}\ \isavar{E}{\isacharparenright}{\kern0pt}\ \isavar{bnd}{\isacharparenright}{\kern0pt}\ \isavar{{\isasymGamma}}\ \isavar{c}\ {\isacharequal}{\kern0pt}\ \isaconst{prf{\isacharunderscore}{\kern0pt}derives{\isachardot}{\kern0pt}entails}\ \isaconst{gi{\isachardot}{\kern0pt}derives}\ \isavar{{\isasymGamma}}\ \isavar{c}}%
}%
\SNIP{SIGA-Paper-Statements:thm:sdt-embedR-iga-langW-0}{%
\isakeywordONE{thm}\isamarkupfalse%
\ sdt{\isacharunderscore}{\kern0pt}embedR{\isacharunderscore}{\kern0pt}iga{\isacharunderscore}{\kern0pt}langW%
\isanewline%
}%
\SNIP{SIGA-Paper-Statements:thm:sdt-embedR-iga-langW-1}{%
\isa{{\isasymlbrakk}\isaconst{sdt{\isacharunderscore}{\kern0pt}tab}\ \isavar{slt}\ \isavar{sR}\ \isavar{E}\ \isavar{ar}\ \isavar{lv}\ \isavar{ante}{\isacharsemicolon}{\kern0pt}\ \isaconst{sri{\isacharunderscore}{\kern0pt}tab{\isachardot}{\kern0pt}sdt{\isacharunderscore}{\kern0pt}decidedW}\ \isavar{E}\ \isavar{ar}\ \isavar{ante}\ {\isacharparenleft}{\kern0pt}\isaconst{prf{\isacharunderscore}{\kern0pt}derives{\isachardot}{\kern0pt}entails}\ \isaconst{gi{\isachardot}{\kern0pt}derives}{\isacharparenright}{\kern0pt}{\isacharsemicolon}{\kern0pt}\ \isaconst{prf{\isacharunderscore}{\kern0pt}derives{\isachardot}{\kern0pt}entails}\ {\isacharparenleft}{\kern0pt}\isaconst{sri{\isacharunderscore}{\kern0pt}host{\isachardot}{\kern0pt}sri{\isacharunderscore}{\kern0pt}derives}\ \isavar{E}\ \isavar{ar}\ \isavar{ante}\ {\isacharparenleft}{\kern0pt}\isaconst{sri{\isacharunderscore}{\kern0pt}tab{\isachardot}{\kern0pt}sdt{\isacharunderscore}{\kern0pt}gfixR}\ \isavar{E}{\isacharparenright}{\kern0pt}\ \isavar{bnd}{\isacharparenright}{\kern0pt}\ \isavar{{\isasymGamma}}\ \isavar{c}{\isacharsemicolon}{\kern0pt}\ \isaconst{wfc}\ \isavar{{\isasymGamma}}{\isacharsemicolon}{\kern0pt}\ \isaconst{wft}\ \isavar{c}{\isasymrbrakk}\ {\isasymLongrightarrow}\ \isaconst{prf{\isacharunderscore}{\kern0pt}derives{\isachardot}{\kern0pt}entails}\ \isaconst{gi{\isachardot}{\kern0pt}derives}\ \isavar{{\isasymGamma}}\ \isavar{c}}%
}%
\SNIP{SIGA-Paper-Statements:thm:sdt-iga-eqRW-0}{%
\isakeywordONE{thm}\isamarkupfalse%
\ sdt{\isacharunderscore}{\kern0pt}iga{\isacharunderscore}{\kern0pt}eqRW%
\isanewline%
}%
\SNIP{SIGA-Paper-Statements:thm:sdt-iga-eqRW-1}{%
\isa{{\isasymlbrakk}\isaconst{sdt{\isacharunderscore}{\kern0pt}tab}\ \isavar{slt}\ \isavar{sR}\ \isavar{E}\ \isavar{ar}\ \isavar{lv}\ \isavar{ante}{\isacharsemicolon}{\kern0pt}\ \isaconst{sri{\isacharunderscore}{\kern0pt}tab{\isachardot}{\kern0pt}sdt{\isacharunderscore}{\kern0pt}decidedW}\ \isavar{E}\ \isavar{ar}\ \isavar{ante}\ {\isacharparenleft}{\kern0pt}\isaconst{prf{\isacharunderscore}{\kern0pt}derives{\isachardot}{\kern0pt}entails}\ \isaconst{gi{\isachardot}{\kern0pt}derives}{\isacharparenright}{\kern0pt}{\isacharsemicolon}{\kern0pt}\ \isaconst{wfc}\ \isavar{{\isasymGamma}}{\isacharsemicolon}{\kern0pt}\ \isaconst{wft}\ \isavar{c}{\isasymrbrakk}\ {\isasymLongrightarrow}\ \isaconst{prf{\isacharunderscore}{\kern0pt}derives{\isachardot}{\kern0pt}entails}\ {\isacharparenleft}{\kern0pt}\isaconst{sri{\isacharunderscore}{\kern0pt}host{\isachardot}{\kern0pt}sri{\isacharunderscore}{\kern0pt}derives}\ \isavar{E}\ \isavar{ar}\ \isavar{ante}\ {\isacharparenleft}{\kern0pt}\isaconst{sri{\isacharunderscore}{\kern0pt}tab{\isachardot}{\kern0pt}sdt{\isacharunderscore}{\kern0pt}gfixR}\ \isavar{E}{\isacharparenright}{\kern0pt}\ \isavar{bnd}{\isacharparenright}{\kern0pt}\ \isavar{{\isasymGamma}}\ \isavar{c}\ {\isacharequal}{\kern0pt}\ \isaconst{prf{\isacharunderscore}{\kern0pt}derives{\isachardot}{\kern0pt}entails}\ \isaconst{gi{\isachardot}{\kern0pt}derives}\ \isavar{{\isasymGamma}}\ \isavar{c}}%
}%
\SNIP{SIGA-Paper-Statements:thm:sdt-vacc-table-not-decided-0}{%
\isakeywordONE{thm}\isamarkupfalse%
\ sdt{\isacharunderscore}{\kern0pt}vacc{\isacharunderscore}{\kern0pt}table{\isacharunderscore}{\kern0pt}not{\isacharunderscore}{\kern0pt}decided%
\isanewline%
}%
\SNIP{SIGA-Paper-Statements:thm:sdt-vacc-table-not-decided-1}{%
\isa{{\isasymnot}\ \isaconst{sri{\isacharunderscore}{\kern0pt}tab{\isachardot}{\kern0pt}sdt{\isacharunderscore}{\kern0pt}decided}\ {\isacharbraceleft}{\kern0pt}{\isadigit{1}}{\isadigit{0}}{\isacharbraceright}{\kern0pt}\ {\isacharparenleft}{\kern0pt}{\isasymlambda}{\isacharunderscore}{\kern0pt}{\isachardot}{\kern0pt}\ {\isadigit{1}}{\isacharparenright}{\kern0pt}\ \isaconst{sgv{\isacharunderscore}{\kern0pt}ante}\ {\isacharparenleft}{\kern0pt}\isaconst{prf{\isacharunderscore}{\kern0pt}derives{\isachardot}{\kern0pt}entails}\ \isaconst{gi{\isachardot}{\kern0pt}derives}{\isacharparenright}{\kern0pt}}%
}%
\SNIP{SIGA-Paper-Statements:thm:sdt-c3-table-not-decided-0}{%
\isakeywordONE{thm}\isamarkupfalse%
\ sdt{\isacharunderscore}{\kern0pt}c{\isadigit{3}}{\isacharunderscore}{\kern0pt}table{\isacharunderscore}{\kern0pt}not{\isacharunderscore}{\kern0pt}decided%
\isanewline%
}%
\SNIP{SIGA-Paper-Statements:thm:sdt-c3-table-not-decided-1}{%
\isa{{\isasymnot}\ \isaconst{sri{\isacharunderscore}{\kern0pt}tab{\isachardot}{\kern0pt}sdt{\isacharunderscore}{\kern0pt}decided}\ {\isacharbraceleft}{\kern0pt}{\isadigit{1}}{\isadigit{0}}{\isacharcomma}{\kern0pt}\ {\isadigit{1}}{\isadigit{1}}{\isacharbraceright}{\kern0pt}\ \isaconst{c{\isadigit{3}}{\isacharunderscore}{\kern0pt}ar}\ \isaconst{c{\isadigit{3}}{\isacharunderscore}{\kern0pt}ante}\ {\isacharparenleft}{\kern0pt}\isaconst{prf{\isacharunderscore}{\kern0pt}derives{\isachardot}{\kern0pt}entails}\ \isaconst{gi{\isachardot}{\kern0pt}derives}{\isacharparenright}{\kern0pt}}%
}%
\SNIP{SIGA-Paper-Statements:thm:sdt-c3-table-not-decidedW-0}{%
\isakeywordONE{thm}\isamarkupfalse%
\ sdt{\isacharunderscore}{\kern0pt}c{\isadigit{3}}{\isacharunderscore}{\kern0pt}table{\isacharunderscore}{\kern0pt}not{\isacharunderscore}{\kern0pt}decidedW%
\isanewline%
}%
\SNIP{SIGA-Paper-Statements:thm:sdt-c3-table-not-decidedW-1}{%
\isa{{\isasymnot}\ \isaconst{sri{\isacharunderscore}{\kern0pt}tab{\isachardot}{\kern0pt}sdt{\isacharunderscore}{\kern0pt}decidedW}\ {\isacharbraceleft}{\kern0pt}{\isadigit{1}}{\isadigit{0}}{\isacharcomma}{\kern0pt}\ {\isadigit{1}}{\isadigit{1}}{\isacharbraceright}{\kern0pt}\ \isaconst{c{\isadigit{3}}{\isacharunderscore}{\kern0pt}ar}\ \isaconst{c{\isadigit{3}}{\isacharunderscore}{\kern0pt}ante}\ {\isacharparenleft}{\kern0pt}\isaconst{prf{\isacharunderscore}{\kern0pt}derives{\isachardot}{\kern0pt}entails}\ \isaconst{gi{\isachardot}{\kern0pt}derives}{\isacharparenright}{\kern0pt}}%
}%
\SNIP{SIGA-Paper-Statements:thm:sdt-not-decided-of-sep-0}{%
\isakeywordONE{thm}\isamarkupfalse%
\ sdt{\isacharunderscore}{\kern0pt}not{\isacharunderscore}{\kern0pt}decided{\isacharunderscore}{\kern0pt}of{\isacharunderscore}{\kern0pt}sep%
\isanewline%
}%
\SNIP{SIGA-Paper-Statements:thm:sdt-not-decided-of-sep-1}{%
\isa{{\isasymlbrakk}\isaconst{sdt{\isacharunderscore}{\kern0pt}tab}\ \isavar{slt}\ \isavar{sR}\ \isavar{E}\ \isavar{ar}\ \isavar{lv}\ \isavar{ante}{\isacharsemicolon}{\kern0pt}\ \isaconst{prf{\isacharunderscore}{\kern0pt}derives{\isachardot}{\kern0pt}entails}\ {\isacharparenleft}{\kern0pt}\isaconst{sri{\isacharunderscore}{\kern0pt}host{\isachardot}{\kern0pt}sri{\isacharunderscore}{\kern0pt}derives}\ \isavar{E}\ \isavar{ar}\ \isavar{ante}\ {\isacharparenleft}{\kern0pt}\isaconst{sri{\isacharunderscore}{\kern0pt}tab{\isachardot}{\kern0pt}sdt{\isacharunderscore}{\kern0pt}gfixR}\ \isavar{E}{\isacharparenright}{\kern0pt}\ \isavar{bnd}{\isacharparenright}{\kern0pt}\ {\isasymemptyset}\ \isavar{c}{\isacharsemicolon}{\kern0pt}\ \isaconst{wft}\ \isavar{c}{\isacharsemicolon}{\kern0pt}\ {\isasymnot}\ \isaconst{prf{\isacharunderscore}{\kern0pt}derives{\isachardot}{\kern0pt}entails}\ \isaconst{gi{\isachardot}{\kern0pt}derives}\ {\isasymemptyset}\ \isavar{c}{\isasymrbrakk}\ {\isasymLongrightarrow}\ {\isasymnot}\ \isaconst{sri{\isacharunderscore}{\kern0pt}tab{\isachardot}{\kern0pt}sdt{\isacharunderscore}{\kern0pt}decided}\ \isavar{E}\ \isavar{ar}\ \isavar{ante}\ {\isacharparenleft}{\kern0pt}\isaconst{prf{\isacharunderscore}{\kern0pt}derives{\isachardot}{\kern0pt}entails}\ \isaconst{gi{\isachardot}{\kern0pt}derives}{\isacharparenright}{\kern0pt}}%
}%
\SNIP{SIGA-Paper-Statements:thm:sdt-vacc-table-not-decided-sep-0}{%
\isakeywordONE{thm}\isamarkupfalse%
\ sdt{\isacharunderscore}{\kern0pt}vacc{\isacharunderscore}{\kern0pt}table{\isacharunderscore}{\kern0pt}not{\isacharunderscore}{\kern0pt}decided{\isacharunderscore}{\kern0pt}sep%
\isanewline%
}%
\SNIP{SIGA-Paper-Statements:thm:sdt-vacc-table-not-decided-sep-1}{%
\isa{{\isasymnot}\ \isaconst{sri{\isacharunderscore}{\kern0pt}tab{\isachardot}{\kern0pt}sdt{\isacharunderscore}{\kern0pt}decided}\ {\isacharbraceleft}{\kern0pt}{\isadigit{1}}{\isadigit{0}}{\isacharbraceright}{\kern0pt}\ {\isacharparenleft}{\kern0pt}{\isasymlambda}{\isacharunderscore}{\kern0pt}{\isachardot}{\kern0pt}\ {\isadigit{1}}{\isacharparenright}{\kern0pt}\ \isaconst{sgv{\isacharunderscore}{\kern0pt}ante}\ {\isacharparenleft}{\kern0pt}\isaconst{prf{\isacharunderscore}{\kern0pt}derives{\isachardot}{\kern0pt}entails}\ \isaconst{gi{\isachardot}{\kern0pt}derives}{\isacharparenright}{\kern0pt}}%
}%
\SNIP{SIGA-Paper-Statements:thm:sdt-vacc-table-not-decidedW-sep-0}{%
\isakeywordONE{thm}\isamarkupfalse%
\ sdt{\isacharunderscore}{\kern0pt}vacc{\isacharunderscore}{\kern0pt}table{\isacharunderscore}{\kern0pt}not{\isacharunderscore}{\kern0pt}decidedW{\isacharunderscore}{\kern0pt}sep%
\isanewline%
}%
\SNIP{SIGA-Paper-Statements:thm:sdt-vacc-table-not-decidedW-sep-1}{%
\isa{{\isasymnot}\ \isaconst{sri{\isacharunderscore}{\kern0pt}tab{\isachardot}{\kern0pt}sdt{\isacharunderscore}{\kern0pt}decidedW}\ {\isacharbraceleft}{\kern0pt}{\isadigit{1}}{\isadigit{0}}{\isacharbraceright}{\kern0pt}\ {\isacharparenleft}{\kern0pt}{\isasymlambda}{\isacharunderscore}{\kern0pt}{\isachardot}{\kern0pt}\ {\isadigit{1}}{\isacharparenright}{\kern0pt}\ \isaconst{sgv{\isacharunderscore}{\kern0pt}ante}\ {\isacharparenleft}{\kern0pt}\isaconst{prf{\isacharunderscore}{\kern0pt}derives{\isachardot}{\kern0pt}entails}\ \isaconst{gi{\isachardot}{\kern0pt}derives}{\isacharparenright}{\kern0pt}}%
}%
\SNIP{SIGA-Paper-Statements:thm:sdt-T1R-WF-0}{%
\isakeywordONE{thm}\isamarkupfalse%
\ sdt{\isacharunderscore}{\kern0pt}T{\isadigit{1}}R{\isacharunderscore}{\kern0pt}WF%
\isanewline%
}%
\SNIP{SIGA-Paper-Statements:thm:sdt-T1R-WF-1}{%
\isa{\isaconst{prf{\isacharunderscore}{\kern0pt}derives{\isachardot}{\kern0pt}entails}\ {\isacharparenleft}{\kern0pt}\isaconst{sri{\isacharunderscore}{\kern0pt}host{\isachardot}{\kern0pt}sri{\isacharunderscore}{\kern0pt}derives}\ {\isacharbraceleft}{\kern0pt}{\isadigit{1}}{\isadigit{0}}{\isacharbraceright}{\kern0pt}\ {\isacharparenleft}{\kern0pt}{\isasymlambda}{\isacharunderscore}{\kern0pt}{\isachardot}{\kern0pt}\ {\isadigit{1}}{\isacharparenright}{\kern0pt}\ \isaconst{sgv{\isacharunderscore}{\kern0pt}ante}\ {\isacharparenleft}{\kern0pt}\isaconst{sri{\isacharunderscore}{\kern0pt}tab{\isachardot}{\kern0pt}sdt{\isacharunderscore}{\kern0pt}gfixR}\ {\isacharbraceleft}{\kern0pt}{\isadigit{1}}{\isadigit{0}}{\isacharbraceright}{\kern0pt}{\isacharparenright}{\kern0pt}\ {\isacharparenleft}{\kern0pt}{\isasymlambda}{\isacharunderscore}{\kern0pt}\ {\isacharunderscore}{\kern0pt}{\isachardot}{\kern0pt}\ {\isacharbrackleft}{\kern0pt}{\isacharbrackright}{\kern0pt}{\isacharparenright}{\kern0pt}{\isacharparenright}{\kern0pt}\ {\isasymemptyset}\ {\isacharparenleft}{\kern0pt}\isaconst{trmWF}\ \isaconst{trmNatD}\ \isaconst{vOp}{\isacharparenright}{\kern0pt}}%
}%
\SNIP{SIGA-Paper-Statements:thm:sdt-separationR-0}{%
\isakeywordONE{thm}\isamarkupfalse%
\ sdt{\isacharunderscore}{\kern0pt}separationR%
\isanewline%
}%
\SNIP{SIGA-Paper-Statements:thm:sdt-separationR-1}{%
\isa{\isaconst{prf{\isacharunderscore}{\kern0pt}derives{\isachardot}{\kern0pt}entails}\ {\isacharparenleft}{\kern0pt}\isaconst{sri{\isacharunderscore}{\kern0pt}host{\isachardot}{\kern0pt}sri{\isacharunderscore}{\kern0pt}derives}\ {\isacharbraceleft}{\kern0pt}{\isadigit{1}}{\isadigit{0}}{\isacharbraceright}{\kern0pt}\ {\isacharparenleft}{\kern0pt}{\isasymlambda}{\isacharunderscore}{\kern0pt}{\isachardot}{\kern0pt}\ {\isadigit{1}}{\isacharparenright}{\kern0pt}\ \isaconst{sgv{\isacharunderscore}{\kern0pt}ante}\ {\isacharparenleft}{\kern0pt}\isaconst{sri{\isacharunderscore}{\kern0pt}tab{\isachardot}{\kern0pt}sdt{\isacharunderscore}{\kern0pt}gfixR}\ {\isacharbraceleft}{\kern0pt}{\isadigit{1}}{\isadigit{0}}{\isacharbraceright}{\kern0pt}{\isacharparenright}{\kern0pt}\ {\isacharparenleft}{\kern0pt}{\isasymlambda}{\isacharunderscore}{\kern0pt}\ {\isacharunderscore}{\kern0pt}{\isachardot}{\kern0pt}\ {\isacharbrackleft}{\kern0pt}{\isacharbrackright}{\kern0pt}{\isacharparenright}{\kern0pt}{\isacharparenright}{\kern0pt}\ {\isasymemptyset}\ {\isacharparenleft}{\kern0pt}\isaconst{trmWF}\ \isaconst{trmNatD}\ \isaconst{vOp}{\isacharparenright}{\kern0pt}\ {\isasymand}\ {\isasymnot}\ \isaconst{prf{\isacharunderscore}{\kern0pt}derives{\isachardot}{\kern0pt}entails}\ \isaconst{gi{\isachardot}{\kern0pt}derives}\ {\isasymemptyset}\ {\isacharparenleft}{\kern0pt}\isaconst{trmWF}\ \isaconst{trmNatD}\ \isaconst{vOp}{\isacharparenright}{\kern0pt}\ {\isasymand}\ {\isacharparenleft}{\kern0pt}{\isasymforall}\isabound{{\isasymGamma}}\ \isabound{c}{\isachardot}{\kern0pt}\ \isaconst{prf{\isacharunderscore}{\kern0pt}derives{\isachardot}{\kern0pt}entails}\ \isaconst{gi{\isachardot}{\kern0pt}derives}\ \isabound{{\isasymGamma}}\ \isabound{c}\ {\isasymlongrightarrow}\ \isaconst{prf{\isacharunderscore}{\kern0pt}derives{\isachardot}{\kern0pt}entails}\ {\isacharparenleft}{\kern0pt}\isaconst{sri{\isacharunderscore}{\kern0pt}host{\isachardot}{\kern0pt}sri{\isacharunderscore}{\kern0pt}derives}\ {\isacharbraceleft}{\kern0pt}{\isadigit{1}}{\isadigit{0}}{\isacharbraceright}{\kern0pt}\ {\isacharparenleft}{\kern0pt}{\isasymlambda}{\isacharunderscore}{\kern0pt}{\isachardot}{\kern0pt}\ {\isadigit{1}}{\isacharparenright}{\kern0pt}\ \isaconst{sgv{\isacharunderscore}{\kern0pt}ante}\ {\isacharparenleft}{\kern0pt}\isaconst{sri{\isacharunderscore}{\kern0pt}tab{\isachardot}{\kern0pt}sdt{\isacharunderscore}{\kern0pt}gfixR}\ {\isacharbraceleft}{\kern0pt}{\isadigit{1}}{\isadigit{0}}{\isacharbraceright}{\kern0pt}{\isacharparenright}{\kern0pt}\ {\isacharparenleft}{\kern0pt}{\isasymlambda}{\isacharunderscore}{\kern0pt}\ {\isacharunderscore}{\kern0pt}{\isachardot}{\kern0pt}\ {\isacharbrackleft}{\kern0pt}{\isacharbrackright}{\kern0pt}{\isacharparenright}{\kern0pt}{\isacharparenright}{\kern0pt}\ \isabound{{\isasymGamma}}\ \isabound{c}{\isacharparenright}{\kern0pt}}%
}%
\SNIP{SIGA-Paper-Statements:thm:sdt-c3R-ConIGA-0}{%
\isakeywordONE{thm}\isamarkupfalse%
\ sdt{\isacharunderscore}{\kern0pt}c{\isadigit{3}}R{\isacharunderscore}{\kern0pt}ConIGA%
\isanewline%
}%
\SNIP{SIGA-Paper-Statements:thm:sdt-c3R-ConIGA-1}{%
\isa{\isaconst{prf{\isacharunderscore}{\kern0pt}derives{\isachardot}{\kern0pt}entails}\ {\isacharparenleft}{\kern0pt}\isaconst{sri{\isacharunderscore}{\kern0pt}host{\isachardot}{\kern0pt}sri{\isacharunderscore}{\kern0pt}derives}\ {\isacharbraceleft}{\kern0pt}{\isadigit{1}}{\isadigit{0}}{\isacharcomma}{\kern0pt}\ {\isadigit{1}}{\isadigit{1}}{\isacharbraceright}{\kern0pt}\ \isaconst{c{\isadigit{3}}{\isacharunderscore}{\kern0pt}ar}\ \isaconst{c{\isadigit{3}}{\isacharunderscore}{\kern0pt}ante}\ {\isacharparenleft}{\kern0pt}\isaconst{sri{\isacharunderscore}{\kern0pt}tab{\isachardot}{\kern0pt}sdt{\isacharunderscore}{\kern0pt}gfixR}\ {\isacharbraceleft}{\kern0pt}{\isadigit{1}}{\isadigit{0}}{\isacharcomma}{\kern0pt}\ {\isadigit{1}}{\isadigit{1}}{\isacharbraceright}{\kern0pt}{\isacharparenright}{\kern0pt}\ {\isacharparenleft}{\kern0pt}{\isasymlambda}{\isacharunderscore}{\kern0pt}\ {\isacharunderscore}{\kern0pt}{\isachardot}{\kern0pt}\ {\isacharbrackleft}{\kern0pt}{\isacharbrackright}{\kern0pt}{\isacharparenright}{\kern0pt}{\isacharparenright}{\kern0pt}\ {\isasymemptyset}\ \isaconst{ConIGA}}%
}%
\SNIP{SIGA-Paper-Statements:thm:sdt-separationC3R-0}{%
\isakeywordONE{thm}\isamarkupfalse%
\ sdt{\isacharunderscore}{\kern0pt}separationC{\isadigit{3}}R%
\isanewline%
}%
\SNIP{SIGA-Paper-Statements:thm:sdt-separationC3R-1}{%
\isa{\isaconst{prf{\isacharunderscore}{\kern0pt}derives{\isachardot}{\kern0pt}entails}\ {\isacharparenleft}{\kern0pt}\isaconst{sri{\isacharunderscore}{\kern0pt}host{\isachardot}{\kern0pt}sri{\isacharunderscore}{\kern0pt}derives}\ {\isacharbraceleft}{\kern0pt}{\isadigit{1}}{\isadigit{0}}{\isacharcomma}{\kern0pt}\ {\isadigit{1}}{\isadigit{1}}{\isacharbraceright}{\kern0pt}\ \isaconst{c{\isadigit{3}}{\isacharunderscore}{\kern0pt}ar}\ \isaconst{c{\isadigit{3}}{\isacharunderscore}{\kern0pt}ante}\ {\isacharparenleft}{\kern0pt}\isaconst{sri{\isacharunderscore}{\kern0pt}tab{\isachardot}{\kern0pt}sdt{\isacharunderscore}{\kern0pt}gfixR}\ {\isacharbraceleft}{\kern0pt}{\isadigit{1}}{\isadigit{0}}{\isacharcomma}{\kern0pt}\ {\isadigit{1}}{\isadigit{1}}{\isacharbraceright}{\kern0pt}{\isacharparenright}{\kern0pt}\ {\isacharparenleft}{\kern0pt}{\isasymlambda}{\isacharunderscore}{\kern0pt}\ {\isacharunderscore}{\kern0pt}{\isachardot}{\kern0pt}\ {\isacharbrackleft}{\kern0pt}{\isacharbrackright}{\kern0pt}{\isacharparenright}{\kern0pt}{\isacharparenright}{\kern0pt}\ {\isasymemptyset}\ \isaconst{ConIGA}\ {\isasymand}\ {\isasymnot}\ \isaconst{prf{\isacharunderscore}{\kern0pt}derives{\isachardot}{\kern0pt}entails}\ \isaconst{gi{\isachardot}{\kern0pt}derives}\ {\isasymemptyset}\ \isaconst{ConIGA}\ {\isasymand}\ {\isacharparenleft}{\kern0pt}{\isasymforall}\isabound{{\isasymGamma}}\ \isabound{c}{\isachardot}{\kern0pt}\ \isaconst{prf{\isacharunderscore}{\kern0pt}derives{\isachardot}{\kern0pt}entails}\ \isaconst{gi{\isachardot}{\kern0pt}derives}\ \isabound{{\isasymGamma}}\ \isabound{c}\ {\isasymlongrightarrow}\ \isaconst{prf{\isacharunderscore}{\kern0pt}derives{\isachardot}{\kern0pt}entails}\ {\isacharparenleft}{\kern0pt}\isaconst{sri{\isacharunderscore}{\kern0pt}host{\isachardot}{\kern0pt}sri{\isacharunderscore}{\kern0pt}derives}\ {\isacharbraceleft}{\kern0pt}{\isadigit{1}}{\isadigit{0}}{\isacharcomma}{\kern0pt}\ {\isadigit{1}}{\isadigit{1}}{\isacharbraceright}{\kern0pt}\ \isaconst{c{\isadigit{3}}{\isacharunderscore}{\kern0pt}ar}\ \isaconst{c{\isadigit{3}}{\isacharunderscore}{\kern0pt}ante}\ {\isacharparenleft}{\kern0pt}\isaconst{sri{\isacharunderscore}{\kern0pt}tab{\isachardot}{\kern0pt}sdt{\isacharunderscore}{\kern0pt}gfixR}\ {\isacharbraceleft}{\kern0pt}{\isadigit{1}}{\isadigit{0}}{\isacharcomma}{\kern0pt}\ {\isadigit{1}}{\isadigit{1}}{\isacharbraceright}{\kern0pt}{\isacharparenright}{\kern0pt}\ {\isacharparenleft}{\kern0pt}{\isasymlambda}{\isacharunderscore}{\kern0pt}\ {\isacharunderscore}{\kern0pt}{\isachardot}{\kern0pt}\ {\isacharbrackleft}{\kern0pt}{\isacharbrackright}{\kern0pt}{\isacharparenright}{\kern0pt}{\isacharparenright}{\kern0pt}\ \isabound{{\isasymGamma}}\ \isabound{c}{\isacharparenright}{\kern0pt}}%
}%
\SNIP{SIGA-Paper-Statements:thm:sdt-T1R-eq-giv-0}{%
\isakeywordONE{thm}\isamarkupfalse%
\ sdt{\isacharunderscore}{\kern0pt}T{\isadigit{1}}R{\isacharunderscore}{\kern0pt}eq{\isacharunderscore}{\kern0pt}giv%
\isanewline%
}%
\SNIP{SIGA-Paper-Statements:thm:sdt-T1R-eq-giv-1}{%
\isa{{\isasymlbrakk}\isaconst{wfc}\ \isavar{{\isasymGamma}}{\isacharsemicolon}{\kern0pt}\ \isaconst{wft}\ \isavar{c}{\isasymrbrakk}\ {\isasymLongrightarrow}\ \isaconst{prf{\isacharunderscore}{\kern0pt}derives{\isachardot}{\kern0pt}entails}\ {\isacharparenleft}{\kern0pt}\isaconst{sri{\isacharunderscore}{\kern0pt}host{\isachardot}{\kern0pt}sri{\isacharunderscore}{\kern0pt}derives}\ {\isacharbraceleft}{\kern0pt}{\isadigit{1}}{\isadigit{0}}{\isacharbraceright}{\kern0pt}\ {\isacharparenleft}{\kern0pt}{\isasymlambda}{\isacharunderscore}{\kern0pt}{\isachardot}{\kern0pt}\ {\isadigit{1}}{\isacharparenright}{\kern0pt}\ \isaconst{sgv{\isacharunderscore}{\kern0pt}ante}\ {\isacharparenleft}{\kern0pt}\isaconst{sri{\isacharunderscore}{\kern0pt}tab{\isachardot}{\kern0pt}sdt{\isacharunderscore}{\kern0pt}gfixR}\ {\isacharbraceleft}{\kern0pt}{\isadigit{1}}{\isadigit{0}}{\isacharbraceright}{\kern0pt}{\isacharparenright}{\kern0pt}\ {\isacharparenleft}{\kern0pt}{\isasymlambda}{\isacharunderscore}{\kern0pt}\ {\isacharunderscore}{\kern0pt}{\isachardot}{\kern0pt}\ {\isacharbrackleft}{\kern0pt}{\isacharbrackright}{\kern0pt}{\isacharparenright}{\kern0pt}{\isacharparenright}{\kern0pt}\ \isavar{{\isasymGamma}}\ \isavar{c}\ {\isacharequal}{\kern0pt}\ \isaconst{prf{\isacharunderscore}{\kern0pt}derives{\isachardot}{\kern0pt}entails}\ {\isacharparenleft}{\kern0pt}\isaconst{giv{\isacharunderscore}{\kern0pt}calc{\isachardot}{\kern0pt}givR}\ \isaconst{vOp}{\isacharparenright}{\kern0pt}\ \isavar{{\isasymGamma}}\ \isavar{c}}%
}%
\SNIP{SIGA-Paper-Statements:thm:sdt-c3R-itb-0}{%
\isakeywordONE{thm}\isamarkupfalse%
\ sdt{\isacharunderscore}{\kern0pt}c{\isadigit{3}}R{\isacharunderscore}{\kern0pt}itb%
\isanewline%
}%
\SNIP{SIGA-Paper-Statements:thm:sdt-c3R-itb-1}{%
\isa{{\isasymlbrakk}\isaconst{wfc}\ \isavar{{\isasymGamma}}{\isacharsemicolon}{\kern0pt}\ \isaconst{wft}\ \isavar{c}{\isacharsemicolon}{\kern0pt}\ \isaconst{prf{\isacharunderscore}{\kern0pt}derives{\isachardot}{\kern0pt}entails}\ {\isacharparenleft}{\kern0pt}\isaconst{sri{\isacharunderscore}{\kern0pt}host{\isachardot}{\kern0pt}sri{\isacharunderscore}{\kern0pt}derives}\ {\isacharbraceleft}{\kern0pt}{\isadigit{1}}{\isadigit{0}}{\isacharcomma}{\kern0pt}\ {\isadigit{1}}{\isadigit{1}}{\isacharbraceright}{\kern0pt}\ \isaconst{c{\isadigit{3}}{\isacharunderscore}{\kern0pt}ar}\ \isaconst{c{\isadigit{3}}{\isacharunderscore}{\kern0pt}ante}\ {\isacharparenleft}{\kern0pt}\isaconst{sri{\isacharunderscore}{\kern0pt}tab{\isachardot}{\kern0pt}sdt{\isacharunderscore}{\kern0pt}gfixR}\ {\isacharbraceleft}{\kern0pt}{\isadigit{1}}{\isadigit{0}}{\isacharcomma}{\kern0pt}\ {\isadigit{1}}{\isadigit{1}}{\isacharbraceright}{\kern0pt}{\isacharparenright}{\kern0pt}\ {\isacharparenleft}{\kern0pt}{\isasymlambda}{\isacharunderscore}{\kern0pt}\ {\isacharunderscore}{\kern0pt}{\isachardot}{\kern0pt}\ {\isacharbrackleft}{\kern0pt}{\isacharbrackright}{\kern0pt}{\isacharparenright}{\kern0pt}{\isacharparenright}{\kern0pt}\ \isavar{{\isasymGamma}}\ \isavar{c}{\isasymrbrakk}\ {\isasymLongrightarrow}\ \isaconst{prf{\isacharunderscore}{\kern0pt}derives{\isachardot}{\kern0pt}entails}\ \isaconst{itb{\isachardot}{\kern0pt}itb{\isacharunderscore}{\kern0pt}derives}\ \isavar{{\isasymGamma}}\ \isavar{c}}%
}%
\SNIP{SIGA-Paper-Statements:context:sdt-hostR-0}{%
\isakeywordONE{context}\isamarkupfalse%
\ sdt{\isacharunderscore}{\kern0pt}hostR%
}%
\SNIP{SIGA-Paper-Statements:thm:sdt-hostR-incl-full-0}{%
\isakeywordONE{thm}\isamarkupfalse%
\ sdt{\isacharunderscore}{\kern0pt}hostR{\isacharunderscore}{\kern0pt}incl{\isacharunderscore}{\kern0pt}full%
\isanewline%
}%
\SNIP{SIGA-Paper-Statements:thm:sdt-hostR-incl-full-1}{%
\isa{\isavar{{\isasymGamma}}\ {\isasymturnstile}\ \isavar{c}\ {\isasymLongrightarrow}\ \isaconst{prf{\isacharunderscore}{\kern0pt}derives{\isachardot}{\kern0pt}entails}\ {\isacharparenleft}{\kern0pt}\isaconst{sri{\isacharunderscore}{\kern0pt}host{\isachardot}{\kern0pt}sri{\isacharunderscore}{\kern0pt}derives}\ \isafree{E}\ \isafree{ar}\ \isafree{ante}\ \isaconst{sgf{\isacharunderscore}{\kern0pt}gfix}\ \isafree{bnd}{\isacharparenright}{\kern0pt}\ \isavar{{\isasymGamma}}\ \isavar{c}}%
}%
\SNIP{SIGA-Paper-Statements:context:sri-tab+3-0}{%
\isakeywordONE{context}\isamarkupfalse%
\ sri{\isacharunderscore}{\kern0pt}tab%
}%
\SNIP{SIGA-Paper-Statements:thm:sds-satA-0}{%
\isakeywordONE{thm}\isamarkupfalse%
\ sds{\isacharunderscore}{\kern0pt}satA{\isachardot}{\kern0pt}simps%
\isanewline%
}%
\SNIP{SIGA-Paper-Statements:thm:sds-satA-1}{%
\isa{\isaconst{sds{\isacharunderscore}{\kern0pt}satA}\ {\isacharparenleft}{\kern0pt}\isaconst{trmVar}\ \isavar{v}{\isacharparenright}{\kern0pt}\ \isavar{n}\ {\isacharequal}{\kern0pt}\ \isaconst{True}\isasep\isanewline
}%
\SNIP{SIGA-Paper-Statements:thm:sds-satA-2}{%
\isaconst{sds{\isacharunderscore}{\kern0pt}satA}\ {\isacharparenleft}{\kern0pt}\isaconst{trmOpr}\ \isavar{op}\ \isavar{nb}\ \isavar{ts}{\isacharparenright}{\kern0pt}\ \isavar{n}\ {\isacharequal}{\kern0pt}\ {\isacharparenleft}{\kern0pt}if\ \isavar{op}\ {\isacharequal}{\kern0pt}\ {\isasymlbrace}\isaconst{roApp}{\isasymrbrace}\ {\isasymand}\ \isavar{nb}\ {\isacharequal}{\kern0pt}\ {\isadigit{0}}\ {\isasymand}\ \isaconst{length}\ \isavar{ts}\ {\isacharequal}{\kern0pt}\ {\isadigit{2}}\ then\ \isaconst{sds{\isacharunderscore}{\kern0pt}satA}\ {\isacharparenleft}{\kern0pt}\isavar{ts}\ {\isacharbang}{\kern0pt}\ {\isadigit{0}}{\isacharparenright}{\kern0pt}\ {\isacharparenleft}{\kern0pt}\isaconst{Suc}\ \isavar{n}{\isacharparenright}{\kern0pt}\ {\isasymand}\ \isaconst{sds{\isacharunderscore}{\kern0pt}sat}\ {\isacharparenleft}{\kern0pt}\isavar{ts}\ {\isacharbang}{\kern0pt}\ {\isadigit{1}}{\isacharparenright}{\kern0pt}\ else\ if\ \isavar{op}\ {\isasymin}\ \isafree{E}\ {\isasymand}\ \isavar{nb}\ {\isacharequal}{\kern0pt}\ {\isadigit{0}}\ {\isasymand}\ \isavar{ts}\ {\isacharequal}{\kern0pt}\ {\isacharbrackleft}{\kern0pt}{\isacharbrackright}{\kern0pt}\ then\ \isaconst{Suc}\ {\isacharparenleft}{\kern0pt}\isafree{ar}\ \isavar{op}{\isacharparenright}{\kern0pt}\ {\isasymle}\ \isavar{n}\ else\ {\isasymforall}\isabound{t}{\isasymin}\isaconst{set}\ \isavar{ts}{\isachardot}{\kern0pt}\ \isaconst{sds{\isacharunderscore}{\kern0pt}sat}\ \isabound{t}{\isacharparenright}{\kern0pt}}%
}%
\SNIP{SIGA-Paper-Statements:thm:sds-satS-def-0}{%
\isakeywordONE{thm}\isamarkupfalse%
\ sds{\isacharunderscore}{\kern0pt}satS{\isacharunderscore}{\kern0pt}def%
\isanewline%
}%
\SNIP{SIGA-Paper-Statements:thm:sds-satS-def-1}{%
\isa{\isaconst{sds{\isacharunderscore}{\kern0pt}satS}\ \isavar{{\isasymGamma}}\ {\isacharequal}{\kern0pt}\ {\isacharparenleft}{\kern0pt}{\isasymforall}\isabound{a}{\isachardot}{\kern0pt}\ \isabound{a}\ {\isacharbar}{\kern0pt}{\isasymin}{\isacharbar}{\kern0pt}\ \isavar{{\isasymGamma}}\ {\isasymlongrightarrow}\ \isaconst{sds{\isacharunderscore}{\kern0pt}sat}\ \isabound{a}{\isacharparenright}{\kern0pt}}%
}%
\SNIP{SIGA-Paper-Statements:thm:sds-N-0}{%
\isakeywordONE{thm}\isamarkupfalse%
\ sds{\isacharunderscore}{\kern0pt}N{\isachardot}{\kern0pt}simps%
\isanewline%
}%
\SNIP{SIGA-Paper-Statements:thm:sds-N-1}{%
\isa{\isaconst{sds{\isacharunderscore}{\kern0pt}N}\ {\isacharparenleft}{\kern0pt}\isaconst{trmVar}\ \isavar{v}{\isacharparenright}{\kern0pt}\ \isavar{us}\ {\isacharequal}{\kern0pt}\ \isaconst{app{\isacharunderscore}{\kern0pt}spine}\ {\isacharparenleft}{\kern0pt}\isaconst{trmVar}\ \isavar{v}{\isacharparenright}{\kern0pt}\ \isavar{us}\isasep\isanewline
}%
\SNIP{SIGA-Paper-Statements:thm:sds-N-2}{%
\isaconst{sds{\isacharunderscore}{\kern0pt}N}\ {\isacharparenleft}{\kern0pt}\isaconst{trmOpr}\ \isavar{op}\ \isavar{nb}\ \isavar{ts}{\isacharparenright}{\kern0pt}\ \isavar{us}\ {\isacharequal}{\kern0pt}\ {\isacharparenleft}{\kern0pt}if\ \isavar{op}\ {\isacharequal}{\kern0pt}\ {\isasymlbrace}\isaconst{roApp}{\isasymrbrace}\ {\isasymand}\ \isavar{nb}\ {\isacharequal}{\kern0pt}\ {\isadigit{0}}\ {\isasymand}\ \isaconst{length}\ \isavar{ts}\ {\isacharequal}{\kern0pt}\ {\isadigit{2}}\ then\ \isaconst{sds{\isacharunderscore}{\kern0pt}N}\ {\isacharparenleft}{\kern0pt}\isavar{ts}\ {\isacharbang}{\kern0pt}\ {\isadigit{0}}{\isacharparenright}{\kern0pt}\ {\isacharparenleft}{\kern0pt}\isaconst{sds{\isacharunderscore}{\kern0pt}n}\ {\isacharparenleft}{\kern0pt}\isavar{ts}\ {\isacharbang}{\kern0pt}\ {\isadigit{1}}{\isacharparenright}{\kern0pt}\ {\isacharhash}{\kern0pt}\ \isavar{us}{\isacharparenright}{\kern0pt}\ else\ if\ \isavar{op}\ {\isasymin}\ \isafree{E}\ {\isasymand}\ \isavar{nb}\ {\isacharequal}{\kern0pt}\ {\isadigit{0}}\ {\isasymand}\ \isavar{ts}\ {\isacharequal}{\kern0pt}\ {\isacharbrackleft}{\kern0pt}{\isacharbrackright}{\kern0pt}\ {\isasymand}\ \isaconst{Suc}\ {\isacharparenleft}{\kern0pt}\isafree{ar}\ \isavar{op}{\isacharparenright}{\kern0pt}\ {\isasymle}\ \isaconst{length}\ \isavar{us}\ then\ \isaconst{app{\isacharunderscore}{\kern0pt}spine}\ {\isacharparenleft}{\kern0pt}\isactrlbold {\isasymnot}\isafree{ante}\ \isavar{op}\ {\isacharparenleft}{\kern0pt}\isaconst{take}\ {\isacharparenleft}{\kern0pt}\isafree{ar}\ \isavar{op}{\isacharparenright}{\kern0pt}\ \isavar{us}{\isacharparenright}{\kern0pt}\ \isactrlbold {\isasymor}\ {\isacharparenleft}{\kern0pt}\isavar{us}\ {\isacharbang}{\kern0pt}\ \isafree{ar}\ \isavar{op}{\isacharparenright}{\kern0pt}{\isacharparenright}{\kern0pt}\ {\isacharparenleft}{\kern0pt}\isaconst{drop}\ {\isacharparenleft}{\kern0pt}\isaconst{Suc}\ {\isacharparenleft}{\kern0pt}\isafree{ar}\ \isavar{op}{\isacharparenright}{\kern0pt}{\isacharparenright}{\kern0pt}\ \isavar{us}{\isacharparenright}{\kern0pt}\ else\ \isaconst{app{\isacharunderscore}{\kern0pt}spine}\ {\isacharparenleft}{\kern0pt}\isaconst{trmOpr}\ \isavar{op}\ \isavar{nb}\ {\isacharparenleft}{\kern0pt}\isaconst{map}\ \isaconst{sds{\isacharunderscore}{\kern0pt}n}\ \isavar{ts}{\isacharparenright}{\kern0pt}{\isacharparenright}{\kern0pt}\ \isavar{us}{\isacharparenright}{\kern0pt}}%
}%
\SNIP{SIGA-Paper-Statements:thm:sdsw-sub1-0}{%
\isakeywordONE{thm}\isamarkupfalse%
\ sdsw{\isacharunderscore}{\kern0pt}sub{\isadigit{1}}%
\isanewline%
}%
\SNIP{SIGA-Paper-Statements:thm:sdsw-sub1-1}{%
\isa{{\isasymlbrakk}\isavar{P}\ {\isasymC}{\isasymlbrakk}\isavar{{\isasymGamma}}\ {\isasymturnstile}\ \isavar{c}{\isasymrbrakk}{\isacharsemicolon}{\kern0pt}\ \isaconst{wfcW}\ {\isacharparenleft}{\kern0pt}\isaconst{wftx}\ \isafree{E}{\isacharparenright}{\kern0pt}\ \isavar{{\isasymGamma}}{\isacharsemicolon}{\kern0pt}\ \isaconst{wftx}\ \isafree{E}\ \isavar{c}{\isacharsemicolon}{\kern0pt}\ \isaconst{wftx}\ \isafree{E}\ \isavar{s}{\isacharsemicolon}{\kern0pt}\ \isaconst{sds{\isacharunderscore}{\kern0pt}sat}\ \isavar{s}{\isasymrbrakk}\ {\isasymLongrightarrow}\ \isaconst{sds{\isacharunderscore}{\kern0pt}wrows}\ \isavar{P}\ {\isacharparenleft}{\kern0pt}{\isacharbrackleft}{\kern0pt}\isavar{v}{\isasymZpinj}\isavar{s}{\isacharbrackright}{\kern0pt}\isavar{{\isasymGamma}}{\isacharparenright}{\kern0pt}\ {\isacharparenleft}{\kern0pt}{\isacharbrackleft}{\kern0pt}\isavar{v}{\isasymZpinj}\isavar{s}{\isacharbrackright}{\kern0pt}\isavar{c}{\isacharparenright}{\kern0pt}}%
}%
\SNIP{SIGA-Paper-Statements:thm:sds-usub-def-0}{%
\isakeywordONE{thm}\isamarkupfalse%
\ sds{\isacharunderscore}{\kern0pt}usub{\isacharunderscore}{\kern0pt}def%
\isanewline%
}%
\SNIP{SIGA-Paper-Statements:thm:sds-usub-def-1}{%
\isa{\isaconst{sds{\isacharunderscore}{\kern0pt}usub}\ \isavar{P}\ \isavar{{\isasymGamma}}\ \isavar{c}\ {\isacharequal}{\kern0pt}\ {\isacharparenleft}{\kern0pt}{\isasymexists}\isabound{{\isasymGamma}{\isadigit{1}}}\ \isabound{c{\isadigit{1}}}\ \isabound{v}\ \isabound{s}{\isachardot}{\kern0pt}\ \isavar{P}\ {\isasymC}{\isasymlbrakk}\isabound{{\isasymGamma}{\isadigit{1}}}\ {\isasymturnstile}\ \isabound{c{\isadigit{1}}}{\isasymrbrakk}\ {\isasymand}\ \isaconst{wfcW}\ {\isacharparenleft}{\kern0pt}\isaconst{wftx}\ \isafree{E}{\isacharparenright}{\kern0pt}\ \isabound{{\isasymGamma}{\isadigit{1}}}\ {\isasymand}\ \isaconst{wftx}\ \isafree{E}\ \isabound{c{\isadigit{1}}}\ {\isasymand}\ \isaconst{wftx}\ \isafree{E}\ \isabound{s}\ {\isasymand}\ {\isasymnot}\ \isaconst{sds{\isacharunderscore}{\kern0pt}sat}\ \isabound{s}\ {\isasymand}\ \isavar{{\isasymGamma}}\ {\isacharequal}{\kern0pt}\ {\isacharbrackleft}{\kern0pt}\isabound{v}{\isasymZpinj}\isabound{s}{\isacharbrackright}{\kern0pt}\isabound{{\isasymGamma}{\isadigit{1}}}\ {\isasymand}\ \isavar{c}\ {\isacharequal}{\kern0pt}\ {\isacharbrackleft}{\kern0pt}\isabound{v}{\isasymZpinj}\isabound{s}{\isacharbrackright}{\kern0pt}\isabound{c{\isadigit{1}}}{\isacharparenright}{\kern0pt}}%
}%
\SNIP{SIGA-Paper-Statements:thm:sds-host-def-0}{%
\isakeywordONE{thm}\isamarkupfalse%
\ sds{\isacharunderscore}{\kern0pt}host{\isacharunderscore}{\kern0pt}def%
\isanewline%
}%
\SNIP{SIGA-Paper-Statements:thm:sds-host-def-1}{%
\isa{\isaconst{sds{\isacharunderscore}{\kern0pt}host}\ \isavar{slt}\ \isavar{sR}\ \isavar{E}\ \isavar{ar}\ \isavar{lv}\ \isavar{ante}\ {\isasymequiv}\ \isaconst{sdt{\isacharunderscore}{\kern0pt}tab}\ \isavar{slt}\ \isavar{sR}\ \isavar{E}\ \isavar{ar}\ \isavar{lv}\ \isavar{ante}}%
}%
\SNIP{SIGA-Paper-Statements:context:sds-host-0}{%
\isakeywordONE{context}\isamarkupfalse%
\ sds{\isacharunderscore}{\kern0pt}host%
}%
\SNIP{SIGA-Paper-Statements:thm:sds-derives-def-0}{%
\isakeywordONE{thm}\isamarkupfalse%
\ sds{\isacharunderscore}{\kern0pt}derives{\isacharunderscore}{\kern0pt}def%
\isanewline%
}%
\SNIP{SIGA-Paper-Statements:thm:sds-derives-def-1}{%
\isa{\isaconst{sds{\isacharunderscore}{\kern0pt}derives}\ \isavar{P}\ \isavar{{\isasymGamma}}\ \isavar{c}\ {\isacharequal}{\kern0pt}\ {\isacharparenleft}{\kern0pt}\isaconst{sds{\isacharunderscore}{\kern0pt}satS}\ \isavar{{\isasymGamma}}\ {\isasymand}\ \isaconst{sds{\isacharunderscore}{\kern0pt}sat}\ \isavar{c}\ {\isasymand}\ {\isacharparenleft}{\kern0pt}\isavar{P}\ {\isasymD}{\isasymlbrakk}\isavar{{\isasymGamma}}\ {\isasymturnstile}\ \isavar{c}{\isasymrbrakk}\ {\isasymor}\ \isaconst{sds{\isacharunderscore}{\kern0pt}wrows}\ \isavar{P}\ \isavar{{\isasymGamma}}\ \isavar{c}\ {\isasymor}\ \isaconst{sri{\isacharunderscore}{\kern0pt}nind}\ \isavar{P}\ \isavar{{\isasymGamma}}\ \isavar{c}\ {\isasymor}\ \isaconst{sri{\isacharunderscore}{\kern0pt}IB}\ \isafree{bnd}\ \isavar{P}\ \isavar{{\isasymGamma}}\ \isavar{c}\ {\isasymor}\ \isaconst{sri{\isacharunderscore}{\kern0pt}E}\ \isavar{P}\ \isavar{{\isasymGamma}}\ \isavar{c}\ {\isasymor}\ \isaconst{sgf{\isacharunderscore}{\kern0pt}gfix}\ \isavar{P}\ \isavar{{\isasymGamma}}\ \isavar{c}{\isacharparenright}{\kern0pt}{\isacharparenright}{\kern0pt}}%
}%
\SNIP{SIGA-Paper-Statements:thm:sds-derivesR-def-0}{%
\isakeywordONE{thm}\isamarkupfalse%
\ sds{\isacharunderscore}{\kern0pt}derivesR{\isacharunderscore}{\kern0pt}def%
\isanewline%
}%
\SNIP{SIGA-Paper-Statements:thm:sds-derivesR-def-1}{%
\isa{\isaconst{sds{\isacharunderscore}{\kern0pt}derivesR}\ \isavar{P}\ \isavar{{\isasymGamma}}\ \isavar{c}\ {\isacharequal}{\kern0pt}\ {\isacharparenleft}{\kern0pt}\isavar{P}\ {\isasymD}{\isasymlbrakk}\isavar{{\isasymGamma}}\ {\isasymturnstile}\ \isavar{c}{\isasymrbrakk}\ {\isasymor}\ \isaconst{sds{\isacharunderscore}{\kern0pt}wrows}\ \isavar{P}\ \isavar{{\isasymGamma}}\ \isavar{c}\ {\isasymor}\ \isaconst{sri{\isacharunderscore}{\kern0pt}nind}\ \isavar{P}\ \isavar{{\isasymGamma}}\ \isavar{c}\ {\isasymor}\ \isaconst{sri{\isacharunderscore}{\kern0pt}IB}\ \isafree{bnd}\ \isavar{P}\ \isavar{{\isasymGamma}}\ \isavar{c}\ {\isasymor}\ \isaconst{sri{\isacharunderscore}{\kern0pt}E}\ \isavar{P}\ \isavar{{\isasymGamma}}\ \isavar{c}\ {\isasymor}\ \isaconst{sgf{\isacharunderscore}{\kern0pt}gfix}\ \isavar{P}\ \isavar{{\isasymGamma}}\ \isavar{c}{\isacharparenright}{\kern0pt}}%
}%
\SNIP{SIGA-Paper-Statements:context:rga+22-0}{%
\isakeywordONE{context}\isamarkupfalse%
\ rga%
}%
\SNIP{SIGA-Paper-Statements:thm:sds-sat-iga-0}{%
\isakeywordONE{thm}\isamarkupfalse%
\ sds{\isacharunderscore}{\kern0pt}sat{\isacharunderscore}{\kern0pt}iga%
\isanewline%
}%
\SNIP{SIGA-Paper-Statements:thm:sds-sat-iga-1}{%
\isa{{\isasymlbrakk}\isaconst{sdt{\isacharunderscore}{\kern0pt}tab}\ \isavar{slt}\ \isavar{sR}\ \isavar{E}\ \isavar{ar}\ \isavar{lv}\ \isavar{ante}{\isacharsemicolon}{\kern0pt}\ \isaconst{sri{\isacharunderscore}{\kern0pt}tab{\isachardot}{\kern0pt}sdt{\isacharunderscore}{\kern0pt}decidedW}\ \isavar{E}\ \isavar{ar}\ \isavar{ante}\ {\isacharparenleft}{\kern0pt}\isaconst{prf{\isacharunderscore}{\kern0pt}derives{\isachardot}{\kern0pt}entails}\ \isaconst{gi{\isachardot}{\kern0pt}derives}{\isacharparenright}{\kern0pt}{\isacharsemicolon}{\kern0pt}\ \isaconst{prf{\isacharunderscore}{\kern0pt}derives{\isachardot}{\kern0pt}valid}\ {\isacharparenleft}{\kern0pt}\isaconst{sds{\isacharunderscore}{\kern0pt}host{\isachardot}{\kern0pt}sds{\isacharunderscore}{\kern0pt}derives}\ \isavar{E}\ \isavar{ar}\ \isavar{ante}\ \isavar{bnd}{\isacharparenright}{\kern0pt}\ \isavar{P}{\isacharsemicolon}{\kern0pt}\ \isavar{P}\ {\isasymC}{\isasymlbrakk}\isavar{{\isasymGamma}}\ {\isasymturnstile}\ \isavar{c}{\isasymrbrakk}{\isacharsemicolon}{\kern0pt}\ \isaconst{wfc}\ \isavar{{\isasymGamma}}{\isacharsemicolon}{\kern0pt}\ \isaconst{wft}\ \isavar{c}{\isasymrbrakk}\ {\isasymLongrightarrow}\ \isaconst{prf{\isacharunderscore}{\kern0pt}derives{\isachardot}{\kern0pt}entails}\ \isaconst{gi{\isachardot}{\kern0pt}derives}\ \isavar{{\isasymGamma}}\ \isavar{c}}%
}%
\SNIP{SIGA-Paper-Statements:thm:sds-iga-eq-0}{%
\isakeywordONE{thm}\isamarkupfalse%
\ sds{\isacharunderscore}{\kern0pt}iga{\isacharunderscore}{\kern0pt}eq%
\isanewline%
}%
\SNIP{SIGA-Paper-Statements:thm:sds-iga-eq-1}{%
\isa{{\isasymlbrakk}\isaconst{sdt{\isacharunderscore}{\kern0pt}tab}\ \isavar{slt}\ \isavar{sR}\ \isavar{E}\ \isavar{ar}\ \isavar{lv}\ \isavar{ante}{\isacharsemicolon}{\kern0pt}\ \isaconst{sri{\isacharunderscore}{\kern0pt}tab{\isachardot}{\kern0pt}sdt{\isacharunderscore}{\kern0pt}decidedW}\ \isavar{E}\ \isavar{ar}\ \isavar{ante}\ {\isacharparenleft}{\kern0pt}\isaconst{prf{\isacharunderscore}{\kern0pt}derives{\isachardot}{\kern0pt}entails}\ \isaconst{gi{\isachardot}{\kern0pt}derives}{\isacharparenright}{\kern0pt}{\isacharsemicolon}{\kern0pt}\ \isaconst{wfc}\ \isavar{{\isasymGamma}}{\isacharsemicolon}{\kern0pt}\ \isaconst{wft}\ \isavar{c}{\isasymrbrakk}\ {\isasymLongrightarrow}\ \isaconst{prf{\isacharunderscore}{\kern0pt}derives{\isachardot}{\kern0pt}entails}\ {\isacharparenleft}{\kern0pt}\isaconst{sds{\isacharunderscore}{\kern0pt}host{\isachardot}{\kern0pt}sds{\isacharunderscore}{\kern0pt}derives}\ \isavar{E}\ \isavar{ar}\ \isavar{ante}\ \isavar{bnd}{\isacharparenright}{\kern0pt}\ \isavar{{\isasymGamma}}\ \isavar{c}\ {\isacharequal}{\kern0pt}\ \isaconst{prf{\isacharunderscore}{\kern0pt}derives{\isachardot}{\kern0pt}entails}\ \isaconst{gi{\isachardot}{\kern0pt}derives}\ \isavar{{\isasymGamma}}\ \isavar{c}}%
}%
\SNIP{SIGA-Paper-Statements:thm:sds-localize-0}{%
\isakeywordONE{thm}\isamarkupfalse%
\ sds{\isacharunderscore}{\kern0pt}localize%
\isanewline%
}%
\SNIP{SIGA-Paper-Statements:thm:sds-localize-1}{%
\isa{{\isasymlbrakk}\isaconst{sdt{\isacharunderscore}{\kern0pt}tab}\ \isavar{slt}\ \isavar{sR}\ \isavar{E}\ \isavar{ar}\ \isavar{lv}\ \isavar{ante}{\isacharsemicolon}{\kern0pt}\ \isaconst{sri{\isacharunderscore}{\kern0pt}tab{\isachardot}{\kern0pt}sdt{\isacharunderscore}{\kern0pt}decidedW}\ \isavar{E}\ \isavar{ar}\ \isavar{ante}\ {\isacharparenleft}{\kern0pt}\isaconst{prf{\isacharunderscore}{\kern0pt}derives{\isachardot}{\kern0pt}entails}\ \isaconst{gi{\isachardot}{\kern0pt}derives}{\isacharparenright}{\kern0pt}{\isacharsemicolon}{\kern0pt}\ \isaconst{prf{\isacharunderscore}{\kern0pt}derives{\isachardot}{\kern0pt}valid}\ {\isacharparenleft}{\kern0pt}\isaconst{sri{\isacharunderscore}{\kern0pt}host{\isachardot}{\kern0pt}sri{\isacharunderscore}{\kern0pt}derives}\ \isavar{E}\ \isavar{ar}\ \isavar{ante}\ {\isacharparenleft}{\kern0pt}\isaconst{sri{\isacharunderscore}{\kern0pt}tab{\isachardot}{\kern0pt}sgf{\isacharunderscore}{\kern0pt}gfix}\ \isavar{E}\ \isavar{ar}{\isacharparenright}{\kern0pt}\ \isavar{bnd}{\isacharparenright}{\kern0pt}\ \isavar{P}{\isacharsemicolon}{\kern0pt}\ \isavar{P}\ {\isasymC}{\isasymlbrakk}\isavar{{\isasymGamma}}\ {\isasymturnstile}\ \isavar{c}{\isasymrbrakk}{\isacharsemicolon}{\kern0pt}\ \isaconst{wfc}\ \isavar{{\isasymGamma}}{\isacharsemicolon}{\kern0pt}\ \isaconst{wft}\ \isavar{c}{\isacharsemicolon}{\kern0pt}\ {\isasymnot}\ \isaconst{prf{\isacharunderscore}{\kern0pt}derives{\isachardot}{\kern0pt}entails}\ \isaconst{gi{\isachardot}{\kern0pt}derives}\ \isavar{{\isasymGamma}}\ \isavar{c}{\isasymrbrakk}\ {\isasymLongrightarrow}\ {\isacharparenleft}{\kern0pt}{\isasymexists}\isabound{{\isasymGamma}{\isacharprime}{\kern0pt}}\ \isabound{c{\isacharprime}{\kern0pt}}{\isachardot}{\kern0pt}\ \isavar{P}\ {\isasymC}{\isasymlbrakk}\isabound{{\isasymGamma}{\isacharprime}{\kern0pt}}\ {\isasymturnstile}\ \isabound{c{\isacharprime}{\kern0pt}}{\isasymrbrakk}\ {\isasymand}\ {\isacharparenleft}{\kern0pt}{\isasymnot}\ \isaconst{sri{\isacharunderscore}{\kern0pt}tab{\isachardot}{\kern0pt}sds{\isacharunderscore}{\kern0pt}satS}\ \isavar{E}\ \isavar{ar}\ \isabound{{\isasymGamma}{\isacharprime}{\kern0pt}}\ {\isasymor}\ {\isasymnot}\ \isaconst{sri{\isacharunderscore}{\kern0pt}tab{\isachardot}{\kern0pt}sds{\isacharunderscore}{\kern0pt}satA}\ \isavar{E}\ \isavar{ar}\ \isabound{c{\isacharprime}{\kern0pt}}\ {\isadigit{0}}{\isacharparenright}{\kern0pt}{\isacharparenright}{\kern0pt}\ {\isasymor}\ {\isacharparenleft}{\kern0pt}{\isasymexists}\isabound{P{\isadigit{1}}}\ \isabound{H}\ \isabound{d}\ \isabound{P{\isadigit{2}}}{\isachardot}{\kern0pt}\ \isavar{P}\ {\isacharequal}{\kern0pt}\ \isabound{P{\isadigit{1}}}\ {\isacharat}{\kern0pt}\ {\isacharparenleft}{\kern0pt}\isabound{H}{\isacharcomma}{\kern0pt}\ \isabound{d}{\isacharparenright}{\kern0pt}\ {\isacharhash}{\kern0pt}\ \isabound{P{\isadigit{2}}}\ {\isasymand}\ \isaconst{sri{\isacharunderscore}{\kern0pt}tab{\isachardot}{\kern0pt}sds{\isacharunderscore}{\kern0pt}usub}\ \isavar{E}\ \isavar{ar}\ \isabound{P{\isadigit{2}}}\ \isabound{H}\ \isabound{d}\ {\isasymand}\ {\isasymnot}\ \isaconst{sds{\isacharunderscore}{\kern0pt}host{\isachardot}{\kern0pt}sds{\isacharunderscore}{\kern0pt}derivesR}\ \isavar{E}\ \isavar{ar}\ \isavar{ante}\ \isavar{bnd}\ \isabound{P{\isadigit{2}}}\ \isabound{H}\ \isabound{d}{\isacharparenright}{\kern0pt}}%
}%
\SNIP{SIGA-Paper-Statements:thm:sds-tiny-iga-eq-0}{%
\isakeywordONE{thm}\isamarkupfalse%
\ sds{\isacharunderscore}{\kern0pt}tiny{\isacharunderscore}{\kern0pt}iga{\isacharunderscore}{\kern0pt}eq%
\isanewline%
}%
\SNIP{SIGA-Paper-Statements:thm:sds-tiny-iga-eq-1}{%
\isa{{\isasymlbrakk}\isaconst{wfc}\ \isavar{{\isasymGamma}}{\isacharsemicolon}{\kern0pt}\ \isaconst{wft}\ \isavar{c}{\isasymrbrakk}\ {\isasymLongrightarrow}\ \isaconst{prf{\isacharunderscore}{\kern0pt}derives{\isachardot}{\kern0pt}entails}\ {\isacharparenleft}{\kern0pt}\isaconst{sds{\isacharunderscore}{\kern0pt}host{\isachardot}{\kern0pt}sds{\isacharunderscore}{\kern0pt}derives}\ {\isacharbraceleft}{\kern0pt}{\isadigit{1}}{\isadigit{0}}{\isacharbraceright}{\kern0pt}\ {\isacharparenleft}{\kern0pt}{\isasymlambda}{\isacharunderscore}{\kern0pt}{\isachardot}{\kern0pt}\ {\isadigit{1}}{\isacharparenright}{\kern0pt}\ \isaconst{sri{\isacharunderscore}{\kern0pt}tiny{\isacharunderscore}{\kern0pt}ante}\ \isavar{bnd}{\isacharparenright}{\kern0pt}\ \isavar{{\isasymGamma}}\ \isavar{c}\ {\isacharequal}{\kern0pt}\ \isaconst{prf{\isacharunderscore}{\kern0pt}derives{\isachardot}{\kern0pt}entails}\ \isaconst{gi{\isachardot}{\kern0pt}derives}\ \isavar{{\isasymGamma}}\ \isavar{c}}%
}%
\SNIP{SIGA-Paper-Statements:thm:sds-pred-iga-eq-0}{%
\isakeywordONE{thm}\isamarkupfalse%
\ sds{\isacharunderscore}{\kern0pt}pred{\isacharunderscore}{\kern0pt}iga{\isacharunderscore}{\kern0pt}eq%
\isanewline%
}%
\SNIP{SIGA-Paper-Statements:thm:sds-pred-iga-eq-1}{%
\isa{{\isasymlbrakk}\isaconst{wfc}\ \isavar{{\isasymGamma}}{\isacharsemicolon}{\kern0pt}\ \isaconst{wft}\ \isavar{c}{\isasymrbrakk}\ {\isasymLongrightarrow}\ \isaconst{prf{\isacharunderscore}{\kern0pt}derives{\isachardot}{\kern0pt}entails}\ {\isacharparenleft}{\kern0pt}\isaconst{sds{\isacharunderscore}{\kern0pt}host{\isachardot}{\kern0pt}sds{\isacharunderscore}{\kern0pt}derives}\ {\isacharbraceleft}{\kern0pt}{\isadigit{1}}{\isadigit{0}}{\isacharbraceright}{\kern0pt}\ {\isacharparenleft}{\kern0pt}{\isasymlambda}{\isacharunderscore}{\kern0pt}{\isachardot}{\kern0pt}\ {\isadigit{2}}{\isacharparenright}{\kern0pt}\ \isaconst{sgf{\isacharunderscore}{\kern0pt}pred{\isacharunderscore}{\kern0pt}ante}\ \isavar{bnd}{\isacharparenright}{\kern0pt}\ \isavar{{\isasymGamma}}\ \isavar{c}\ {\isacharequal}{\kern0pt}\ \isaconst{prf{\isacharunderscore}{\kern0pt}derives{\isachardot}{\kern0pt}entails}\ \isaconst{gi{\isachardot}{\kern0pt}derives}\ \isavar{{\isasymGamma}}\ \isavar{c}}%
}%
\SNIP{SIGA-Paper-Statements:thm:sds-pred-iga-eqRW-0}{%
\isakeywordONE{thm}\isamarkupfalse%
\ sds{\isacharunderscore}{\kern0pt}pred{\isacharunderscore}{\kern0pt}iga{\isacharunderscore}{\kern0pt}eqRW%
\isanewline%
}%
\SNIP{SIGA-Paper-Statements:thm:sds-pred-iga-eqRW-1}{%
\isa{{\isasymlbrakk}\isaconst{wfc}\ \isavar{{\isasymGamma}}{\isacharsemicolon}{\kern0pt}\ \isaconst{wft}\ \isavar{c}{\isasymrbrakk}\ {\isasymLongrightarrow}\ \isaconst{prf{\isacharunderscore}{\kern0pt}derives{\isachardot}{\kern0pt}entails}\ {\isacharparenleft}{\kern0pt}\isaconst{sri{\isacharunderscore}{\kern0pt}host{\isachardot}{\kern0pt}sri{\isacharunderscore}{\kern0pt}derives}\ {\isacharbraceleft}{\kern0pt}{\isadigit{1}}{\isadigit{0}}{\isacharbraceright}{\kern0pt}\ {\isacharparenleft}{\kern0pt}{\isasymlambda}{\isacharunderscore}{\kern0pt}{\isachardot}{\kern0pt}\ {\isadigit{2}}{\isacharparenright}{\kern0pt}\ \isaconst{sgf{\isacharunderscore}{\kern0pt}pred{\isacharunderscore}{\kern0pt}ante}\ {\isacharparenleft}{\kern0pt}\isaconst{sri{\isacharunderscore}{\kern0pt}tab{\isachardot}{\kern0pt}sdt{\isacharunderscore}{\kern0pt}gfixR}\ {\isacharbraceleft}{\kern0pt}{\isadigit{1}}{\isadigit{0}}{\isacharbraceright}{\kern0pt}{\isacharparenright}{\kern0pt}\ \isavar{bnd}{\isacharparenright}{\kern0pt}\ \isavar{{\isasymGamma}}\ \isavar{c}\ {\isacharequal}{\kern0pt}\ \isaconst{prf{\isacharunderscore}{\kern0pt}derives{\isachardot}{\kern0pt}entails}\ \isaconst{gi{\isachardot}{\kern0pt}derives}\ \isavar{{\isasymGamma}}\ \isavar{c}}%
}%
\SNIP{SIGA-Paper-Statements:thm:sds-pred-body-0}{%
\isakeywordONE{thm}\isamarkupfalse%
\ sds{\isacharunderscore}{\kern0pt}pred{\isacharunderscore}{\kern0pt}body%
\isanewline%
}%
\SNIP{SIGA-Paper-Statements:thm:sds-pred-body-1}{%
\isa{\isaconst{sri{\isacharunderscore}{\kern0pt}tab{\isachardot}{\kern0pt}sgf{\isacharunderscore}{\kern0pt}pos}\ {\isacharbraceleft}{\kern0pt}{\isadigit{1}}{\isadigit{0}}{\isacharbraceright}{\kern0pt}\ {\isacharparenleft}{\kern0pt}{\isasymlambda}{\isacharunderscore}{\kern0pt}{\isachardot}{\kern0pt}\ {\isadigit{2}}{\isacharparenright}{\kern0pt}\ {\isadigit{1}}\ {\isacharparenleft}{\kern0pt}\isaconst{sgf{\isacharunderscore}{\kern0pt}ex{\isachardot}{\kern0pt}sgf{\isacharunderscore}{\kern0pt}accPhi}\ {\isadigit{1}}{\isadigit{0}}{\isacharparenright}{\kern0pt}\isasep\isanewline
}%
\SNIP{SIGA-Paper-Statements:thm:sds-pred-body-2}{%
{\isasymnot}\ \isaconst{sri{\isacharunderscore}{\kern0pt}tab{\isachardot}{\kern0pt}sgf{\isacharunderscore}{\kern0pt}posR}\ {\isadigit{1}}\ {\isacharparenleft}{\kern0pt}\isaconst{sgf{\isacharunderscore}{\kern0pt}ex{\isachardot}{\kern0pt}sgf{\isacharunderscore}{\kern0pt}accPhi}\ {\isadigit{1}}{\isadigit{0}}{\isacharparenright}{\kern0pt}}%
}%
\SNIP{SIGA-Paper-Statements:thm:sds-pred-ctl-0}{%
\isakeywordONE{thm}\isamarkupfalse%
\ sds{\isacharunderscore}{\kern0pt}pred{\isacharunderscore}{\kern0pt}ctl%
\isanewline%
}%
\SNIP{SIGA-Paper-Statements:thm:sds-pred-ctl-1}{%
\isa{{\isasymexists}\isabound{P}{\isachardot}{\kern0pt}\ \isaconst{prf{\isacharunderscore}{\kern0pt}derives{\isachardot}{\kern0pt}valid}\ {\isacharparenleft}{\kern0pt}\isaconst{sds{\isacharunderscore}{\kern0pt}host{\isachardot}{\kern0pt}sds{\isacharunderscore}{\kern0pt}derives}\ {\isacharbraceleft}{\kern0pt}{\isadigit{1}}{\isadigit{0}}{\isacharbraceright}{\kern0pt}\ {\isacharparenleft}{\kern0pt}{\isasymlambda}{\isacharunderscore}{\kern0pt}{\isachardot}{\kern0pt}\ {\isadigit{2}}{\isacharparenright}{\kern0pt}\ \isaconst{sgf{\isacharunderscore}{\kern0pt}pred{\isacharunderscore}{\kern0pt}ante}\ {\isacharparenleft}{\kern0pt}{\isasymlambda}{\isacharunderscore}{\kern0pt}\ {\isacharunderscore}{\kern0pt}{\isachardot}{\kern0pt}\ {\isacharbrackleft}{\kern0pt}{\isacharbrackright}{\kern0pt}{\isacharparenright}{\kern0pt}{\isacharparenright}{\kern0pt}\ {\isacharparenleft}{\kern0pt}{\isacharparenleft}{\kern0pt}{\isacharbraceleft}{\kern0pt}{\isacharbar}{\kern0pt}{\isacharbar}{\kern0pt}{\isacharbraceright}{\kern0pt}{\isacharcomma}{\kern0pt}\ \isactrlbold {\isasymnot}\isactrlbold {\isadigit{0}}\ \isactrlbold {\isacharequal}{\kern0pt}\ \isactrlbold S\ \isactrlbold {\isadigit{0}}{\isacharparenright}{\kern0pt}\ {\isacharhash}{\kern0pt}\ \isabound{P}{\isacharparenright}{\kern0pt}\ {\isasymand}\ \isabound{P}\ {\isasymC}{\isasymlbrakk}{\isacharbraceleft}{\kern0pt}{\isacharbar}{\kern0pt}{\isacharbar}{\kern0pt}{\isacharbraceright}{\kern0pt}\ {\isasymturnstile}\ \isaconst{sgf{\isacharunderscore}{\kern0pt}Gfix}\ {\isacharparenleft}{\kern0pt}\isaconst{sgf{\isacharunderscore}{\kern0pt}ex{\isachardot}{\kern0pt}sgf{\isacharunderscore}{\kern0pt}accPhi}\ {\isadigit{1}}{\isadigit{0}}{\isacharparenright}{\kern0pt}\ \isactrlbold {\isasymcdot}\ \isactrlbold {\isadigit{0}}{\isasymrbrakk}\ {\isasymand}\ \isabound{P}\ {\isasymC}{\isasymlbrakk}{\isacharbraceleft}{\kern0pt}{\isacharbar}{\kern0pt}\isactrlbold v\isactrlsub {\isadigit{0}}\ \isactrlbold N{\isacharcomma}{\kern0pt}\ \isaconst{bsub}\ \isactrlbold v\isactrlsub {\isadigit{0}}\ {\isacharparenleft}{\kern0pt}\isaconst{sgf{\isacharunderscore}{\kern0pt}asub}\ {\isacharparenleft}{\kern0pt}\isactrlbold {\isasymlambda}\isaconst{sgf{\isacharunderscore}{\kern0pt}ex{\isachardot}{\kern0pt}sgf{\isacharunderscore}{\kern0pt}accC}{\isacharparenright}{\kern0pt}\ {\isacharparenleft}{\kern0pt}\isaconst{sgf{\isacharunderscore}{\kern0pt}ex{\isachardot}{\kern0pt}sgf{\isacharunderscore}{\kern0pt}accPhi}\ {\isadigit{1}}{\isadigit{0}}{\isacharparenright}{\kern0pt}{\isacharparenright}{\kern0pt}{\isacharbar}{\kern0pt}{\isacharbraceright}{\kern0pt}\ {\isasymturnstile}\ \isaconst{bsub}\ \isactrlbold v\isactrlsub {\isadigit{0}}\ \isaconst{sgf{\isacharunderscore}{\kern0pt}ex{\isachardot}{\kern0pt}sgf{\isacharunderscore}{\kern0pt}accC}{\isasymrbrakk}\ {\isasymand}\ \isabound{P}\ {\isasymC}{\isasymlbrakk}{\isacharbraceleft}{\kern0pt}{\isacharbar}{\kern0pt}{\isacharbar}{\kern0pt}{\isacharbraceright}{\kern0pt}\ {\isasymturnstile}\ \isactrlbold {\isadigit{0}}\ \isactrlbold N{\isasymrbrakk}\ {\isasymand}\ \isaconst{sri{\isacharunderscore}{\kern0pt}tab{\isachardot}{\kern0pt}sgf{\isacharunderscore}{\kern0pt}gfix}\ {\isacharbraceleft}{\kern0pt}{\isadigit{1}}{\isadigit{0}}{\isacharbraceright}{\kern0pt}\ {\isacharparenleft}{\kern0pt}{\isasymlambda}{\isacharunderscore}{\kern0pt}{\isachardot}{\kern0pt}\ {\isadigit{2}}{\isacharparenright}{\kern0pt}\ \isabound{P}\ {\isacharbraceleft}{\kern0pt}{\isacharbar}{\kern0pt}{\isacharbar}{\kern0pt}{\isacharbraceright}{\kern0pt}\ {\isacharparenleft}{\kern0pt}\isactrlbold {\isasymnot}\isactrlbold {\isadigit{0}}\ \isactrlbold {\isacharequal}{\kern0pt}\ \isactrlbold S\ \isactrlbold {\isadigit{0}}{\isacharparenright}{\kern0pt}\isasep\isanewline
}%
\SNIP{SIGA-Paper-Statements:thm:sds-pred-ctl-2}{%
\isaconst{prf{\isacharunderscore}{\kern0pt}derives{\isachardot}{\kern0pt}entails}\ \isaconst{gi{\isachardot}{\kern0pt}derives}\ {\isacharbraceleft}{\kern0pt}{\isacharbar}{\kern0pt}{\isacharbar}{\kern0pt}{\isacharbraceright}{\kern0pt}\ {\isacharparenleft}{\kern0pt}\isactrlbold {\isasymnot}\isactrlbold {\isadigit{0}}\ \isactrlbold {\isacharequal}{\kern0pt}\ \isactrlbold S\ \isactrlbold {\isadigit{0}}{\isacharparenright}{\kern0pt}}%
}%
\SNIP{SIGA-Paper-Statements:context:rga+23-0}{%
\isakeywordONE{context}\isamarkupfalse%
\ rga%
}%
\SNIP{SIGA-Paper-Statements:thm:sc-E-def-0}{%
\isakeywordONE{thm}\isamarkupfalse%
\ sc{\isacharunderscore}{\kern0pt}E{\isacharunderscore}{\kern0pt}def%
\isanewline%
}%
\SNIP{SIGA-Paper-Statements:thm:sc-E-def-1}{%
\isa{\isaconst{sc{\isacharunderscore}{\kern0pt}E}\ {\isasymequiv}\ {\isacharbraceleft}{\kern0pt}\isabound{k}{\isachardot}{\kern0pt}\ {\isadigit{1}}{\isadigit{0}}{\isadigit{0}}{\isadigit{0}}\ {\isasymle}\ \isabound{k}{\isacharbraceright}{\kern0pt}}%
}%
\SNIP{SIGA-Paper-Statements:thm:sc-T-def-0}{%
\isakeywordONE{thm}\isamarkupfalse%
\ sc{\isacharunderscore}{\kern0pt}T{\isacharunderscore}{\kern0pt}def%
\isanewline%
}%
\SNIP{SIGA-Paper-Statements:thm:sc-T-def-1}{%
\isa{\isaconst{sc{\isacharunderscore}{\kern0pt}T}\ \isavar{k}\ {\isasymequiv}\ \isaconst{decode}\ {\isacharparenleft}{\kern0pt}\isaconst{sc{\isacharunderscore}{\kern0pt}tc}\ \isavar{k}{\isacharparenright}{\kern0pt}}%
}%
\SNIP{SIGA-Paper-Statements:thm:sc-ar-def-0}{%
\isakeywordONE{thm}\isamarkupfalse%
\ sc{\isacharunderscore}{\kern0pt}ar{\isacharunderscore}{\kern0pt}def%
\isanewline%
}%
\SNIP{SIGA-Paper-Statements:thm:sc-ar-def-1}{%
\isa{\isaconst{sc{\isacharunderscore}{\kern0pt}ar}\ \isavar{k}\ {\isasymequiv}\ \isaconst{cpx}\ {\isacharparenleft}{\kern0pt}\isaconst{cpy}\ {\isacharparenleft}{\kern0pt}\isaconst{cpy}\ {\isacharparenleft}{\kern0pt}\isavar{k}\ {\isacharminus}{\kern0pt}\ {\isadigit{1}}{\isadigit{0}}{\isadigit{0}}{\isadigit{0}}{\isacharparenright}{\kern0pt}{\isacharparenright}{\kern0pt}{\isacharparenright}{\kern0pt}}%
}%
\SNIP{SIGA-Paper-Statements:thm:sc-rk-def-0}{%
\isakeywordONE{thm}\isamarkupfalse%
\ sc{\isacharunderscore}{\kern0pt}rk{\isacharunderscore}{\kern0pt}def%
\isanewline%
}%
\SNIP{SIGA-Paper-Statements:thm:sc-rk-def-1}{%
\isa{\isaconst{sc{\isacharunderscore}{\kern0pt}rk}\ \isavar{k}\ {\isasymequiv}\ \isaconst{cpx}\ {\isacharparenleft}{\kern0pt}\isaconst{cpy}\ {\isacharparenleft}{\kern0pt}\isaconst{cpy}\ {\isacharparenleft}{\kern0pt}\isaconst{cpy}\ {\isacharparenleft}{\kern0pt}\isavar{k}\ {\isacharminus}{\kern0pt}\ {\isadigit{1}}{\isadigit{0}}{\isadigit{0}}{\isadigit{0}}{\isacharparenright}{\kern0pt}{\isacharparenright}{\kern0pt}{\isacharparenright}{\kern0pt}{\isacharparenright}{\kern0pt}}%
}%
\SNIP{SIGA-Paper-Statements:thm:sc-ante-def-0}{%
\isakeywordONE{thm}\isamarkupfalse%
\ sc{\isacharunderscore}{\kern0pt}ante{\isacharunderscore}{\kern0pt}def%
\isanewline%
}%
\SNIP{SIGA-Paper-Statements:thm:sc-ante-def-1}{%
\isa{\isaconst{sc{\isacharunderscore}{\kern0pt}ante}\ \isavar{A}\ \isavar{sR}\ \isavar{k}\ \isavar{ts}\ {\isasymequiv}\ if\ \isaconst{sc{\isacharunderscore}{\kern0pt}good}\ \isavar{A}\ \isavar{k}\ {\isasymand}\ \isaconst{length}\ \isavar{ts}\ {\isacharequal}{\kern0pt}\ \isaconst{sc{\isacharunderscore}{\kern0pt}ar}\ \isavar{k}\ then\ if\ \isaconst{sc{\isacharunderscore}{\kern0pt}kd}\ \isavar{k}\ {\isacharequal}{\kern0pt}\ \isaconst{sc{\isacharunderscore}{\kern0pt}kLv}\ then\ \isaconst{sri{\isacharunderscore}{\kern0pt}acc}\ {\isacharparenleft}{\kern0pt}\isavar{sR}\ {\isacharparenleft}{\kern0pt}\isaconst{sc{\isacharunderscore}{\kern0pt}rk}\ \isavar{k}{\isacharparenright}{\kern0pt}{\isacharparenright}{\kern0pt}\ \isactrlbold {\isasymcdot}\ \isaconst{hd}\ \isavar{ts}\ \isactrlbold {\isasymand}\ \isaconst{sc{\isacharunderscore}{\kern0pt}bd}\ \isavar{sR}\ \isavar{k}\ \isavar{ts}\ else\ \isaconst{sc{\isacharunderscore}{\kern0pt}bd}\ \isavar{sR}\ \isavar{k}\ \isavar{ts}\ else\ \isactrlbold {\isadigit{0}}\ \isactrlbold {\isacharequal}{\kern0pt}\ \isactrlbold S\ \isactrlbold {\isadigit{0}}}%
}%
\SNIP{SIGA-Paper-Statements:thm:sc-A0-def-0}{%
\isakeywordONE{thm}\isamarkupfalse%
\ sc{\isacharunderscore}{\kern0pt}A{\isadigit{0}}{\isacharunderscore}{\kern0pt}def%
\isanewline%
}%
\SNIP{SIGA-Paper-Statements:thm:sc-A0-def-1}{%
\isa{\isaconst{sc{\isacharunderscore}{\kern0pt}A{\isadigit{0}}}\ {\isasymequiv}\ {\isacharbraceleft}{\kern0pt}\isaconst{sc{\isacharunderscore}{\kern0pt}iN}{\isacharcomma}{\kern0pt}\ \isaconst{sc{\isacharunderscore}{\kern0pt}iC}{\isacharcomma}{\kern0pt}\ \isaconst{sc{\isacharunderscore}{\kern0pt}iP}{\isacharbraceright}{\kern0pt}}%
}%
\SNIP{SIGA-Paper-Statements:thm:sc-P0-def-0}{%
\isakeywordONE{thm}\isamarkupfalse%
\ sc{\isacharunderscore}{\kern0pt}P{\isadigit{0}}{\isacharunderscore}{\kern0pt}def%
\isanewline%
}%
\SNIP{SIGA-Paper-Statements:thm:sc-P0-def-1}{%
\isa{\isaconst{sc{\isacharunderscore}{\kern0pt}P{\isadigit{0}}}\ {\isasymequiv}\ {\isacharparenleft}{\kern0pt}\isaconst{sc{\isacharunderscore}{\kern0pt}lt{\isadigit{0}}}{\isacharcomma}{\kern0pt}\ \isaconst{sc{\isacharunderscore}{\kern0pt}R{\isadigit{0}}}{\isacharparenright}{\kern0pt}}%
}%
\SNIP{SIGA-Paper-Statements:thm:sc-tab-0}{%
\isakeywordONE{thm}\isamarkupfalse%
\ sc{\isacharunderscore}{\kern0pt}tab%
\isanewline%
}%
\SNIP{SIGA-Paper-Statements:thm:sc-tab-1}{%
\isa{\isaconst{sri{\isacharunderscore}{\kern0pt}ord}\ \isavar{sR}\ {\isasymLongrightarrow}\ \isaconst{sri{\isacharunderscore}{\kern0pt}tab}\ \isavar{slt}\ \isavar{sR}\ \isaconst{sc{\isacharunderscore}{\kern0pt}E}\ \isaconst{sc{\isacharunderscore}{\kern0pt}ar}\ \isaconst{sc{\isacharunderscore}{\kern0pt}rk}\ {\isacharparenleft}{\kern0pt}\isaconst{sc{\isacharunderscore}{\kern0pt}ante}\ \isavar{A}\ \isavar{sR}{\isacharparenright}{\kern0pt}}%
}%
\SNIP{SIGA-Paper-Statements:thm:sc-sound-0}{%
\isakeywordONE{thm}\isamarkupfalse%
\ sc{\isacharunderscore}{\kern0pt}sound%
\isanewline%
}%
\SNIP{SIGA-Paper-Statements:thm:sc-sound-1}{%
\isa{\isaconst{sri{\isacharunderscore}{\kern0pt}ordv}\ \isavar{slt}\ \isavar{sR}\ {\isasymLongrightarrow}\ \isaconst{sri{\isacharunderscore}{\kern0pt}sound}\ \isavar{slt}\ \isavar{sR}\ \isaconst{sc{\isacharunderscore}{\kern0pt}E}\ \isaconst{sc{\isacharunderscore}{\kern0pt}ar}\ \isaconst{sc{\isacharunderscore}{\kern0pt}rk}\ {\isacharparenleft}{\kern0pt}\isaconst{sc{\isacharunderscore}{\kern0pt}ante}\ \isavar{A}\ \isavar{sR}{\isacharparenright}{\kern0pt}\ {\isacharparenleft}{\kern0pt}\isaconst{sri{\isacharunderscore}{\kern0pt}tab{\isachardot}{\kern0pt}sgf{\isacharunderscore}{\kern0pt}gfix}\ \isaconst{sc{\isacharunderscore}{\kern0pt}E}\ \isaconst{sc{\isacharunderscore}{\kern0pt}ar}{\isacharparenright}{\kern0pt}}%
}%
\SNIP{SIGA-Paper-Statements:thm:sc-consistent-0}{%
\isakeywordONE{thm}\isamarkupfalse%
\ sc{\isacharunderscore}{\kern0pt}consistent%
\isanewline%
}%
\SNIP{SIGA-Paper-Statements:thm:sc-consistent-1}{%
\isa{\isaconst{sri{\isacharunderscore}{\kern0pt}ordv}\ \isavar{slt}\ \isavar{sR}\ {\isasymLongrightarrow}\ {\isasymnot}\ \isaconst{prf{\isacharunderscore}{\kern0pt}derives{\isachardot}{\kern0pt}entails}\ {\isacharparenleft}{\kern0pt}\isaconst{sri{\isacharunderscore}{\kern0pt}host{\isachardot}{\kern0pt}sri{\isacharunderscore}{\kern0pt}derives}\ \isaconst{sc{\isacharunderscore}{\kern0pt}E}\ \isaconst{sc{\isacharunderscore}{\kern0pt}ar}\ {\isacharparenleft}{\kern0pt}\isaconst{sc{\isacharunderscore}{\kern0pt}ante}\ \isavar{A}\ \isavar{sR}{\isacharparenright}{\kern0pt}\ {\isacharparenleft}{\kern0pt}\isaconst{sri{\isacharunderscore}{\kern0pt}tab{\isachardot}{\kern0pt}sgf{\isacharunderscore}{\kern0pt}gfix}\ \isaconst{sc{\isacharunderscore}{\kern0pt}E}\ \isaconst{sc{\isacharunderscore}{\kern0pt}ar}{\isacharparenright}{\kern0pt}\ {\isacharparenleft}{\kern0pt}{\isasymlambda}{\isacharunderscore}{\kern0pt}\ {\isacharunderscore}{\kern0pt}{\isachardot}{\kern0pt}\ {\isacharbrackleft}{\kern0pt}{\isacharbrackright}{\kern0pt}{\isacharparenright}{\kern0pt}{\isacharparenright}{\kern0pt}\ {\isasymemptyset}\ {\isacharparenleft}{\kern0pt}\isactrlbold {\isadigit{0}}\ \isactrlbold {\isacharequal}{\kern0pt}\ \isactrlbold n{\isadigit{1}}{\isacharparenright}{\kern0pt}}%
}%
\SNIP{SIGA-Paper-Statements:thm:sc-extension-0}{%
\isakeywordONE{thm}\isamarkupfalse%
\ sc{\isacharunderscore}{\kern0pt}extension%
\isanewline%
}%
\SNIP{SIGA-Paper-Statements:thm:sc-extension-1}{%
\isa{{\isasymlbrakk}\isaconst{sri{\isacharunderscore}{\kern0pt}ord}\ \isavar{sR}{\isacharsemicolon}{\kern0pt}\ \isaconst{sri{\isacharunderscore}{\kern0pt}tab}\ \isavar{slt{\isacharprime}{\kern0pt}}\ \isavar{sR{\isacharprime}{\kern0pt}}\ \isaconst{sc{\isacharunderscore}{\kern0pt}E}\ \isavar{ar{\isacharprime}{\kern0pt}}\ \isavar{lv{\isacharprime}{\kern0pt}}\ \isavar{ante{\isacharprime}{\kern0pt}}{\isacharsemicolon}{\kern0pt}\ {\isasymAnd}\isabound{k}{\isachardot}{\kern0pt}\ \isabound{k}\ {\isasymin}\ \isaconst{sc{\isacharunderscore}{\kern0pt}G}\ \isavar{A}\ {\isasymLongrightarrow}\ \isavar{ar{\isacharprime}{\kern0pt}}\ \isabound{k}\ {\isacharequal}{\kern0pt}\ \isaconst{sc{\isacharunderscore}{\kern0pt}ar}\ \isabound{k}{\isacharsemicolon}{\kern0pt}\ {\isasymAnd}\isabound{k}\ \isabound{ts}{\isachardot}{\kern0pt}\ {\isasymlbrakk}\isabound{k}\ {\isasymin}\ \isaconst{sc{\isacharunderscore}{\kern0pt}G}\ \isavar{A}{\isacharsemicolon}{\kern0pt}\ \isaconst{length}\ \isabound{ts}\ {\isacharequal}{\kern0pt}\ \isaconst{sc{\isacharunderscore}{\kern0pt}ar}\ \isabound{k}{\isasymrbrakk}\ {\isasymLongrightarrow}\ \isavar{ante{\isacharprime}{\kern0pt}}\ \isabound{k}\ \isabound{ts}\ {\isacharequal}{\kern0pt}\ \isaconst{sc{\isacharunderscore}{\kern0pt}ante}\ \isavar{A}\ \isavar{sR}\ \isabound{k}\ \isabound{ts}{\isacharsemicolon}{\kern0pt}\ \isaconst{prf{\isacharunderscore}{\kern0pt}derives{\isachardot}{\kern0pt}entails}\ {\isacharparenleft}{\kern0pt}\isaconst{sri{\isacharunderscore}{\kern0pt}host{\isachardot}{\kern0pt}sri{\isacharunderscore}{\kern0pt}derives}\ \isaconst{sc{\isacharunderscore}{\kern0pt}E}\ \isaconst{sc{\isacharunderscore}{\kern0pt}ar}\ {\isacharparenleft}{\kern0pt}\isaconst{sc{\isacharunderscore}{\kern0pt}ante}\ \isavar{A}\ \isavar{sR}{\isacharparenright}{\kern0pt}\ {\isacharparenleft}{\kern0pt}\isaconst{sri{\isacharunderscore}{\kern0pt}tab{\isachardot}{\kern0pt}sgf{\isacharunderscore}{\kern0pt}gfix}\ \isaconst{sc{\isacharunderscore}{\kern0pt}E}\ \isaconst{sc{\isacharunderscore}{\kern0pt}ar}{\isacharparenright}{\kern0pt}\ {\isacharparenleft}{\kern0pt}{\isasymlambda}{\isacharunderscore}{\kern0pt}\ {\isacharunderscore}{\kern0pt}{\isachardot}{\kern0pt}\ {\isacharbrackleft}{\kern0pt}{\isacharbrackright}{\kern0pt}{\isacharparenright}{\kern0pt}{\isacharparenright}{\kern0pt}\ \isavar{{\isasymGamma}}\ \isavar{c}{\isasymrbrakk}\ {\isasymLongrightarrow}\ \isaconst{prf{\isacharunderscore}{\kern0pt}derives{\isachardot}{\kern0pt}entails}\ {\isacharparenleft}{\kern0pt}\isaconst{sri{\isacharunderscore}{\kern0pt}host{\isachardot}{\kern0pt}sri{\isacharunderscore}{\kern0pt}derives}\ \isaconst{sc{\isacharunderscore}{\kern0pt}E}\ \isavar{ar{\isacharprime}{\kern0pt}}\ \isavar{ante{\isacharprime}{\kern0pt}}\ {\isacharparenleft}{\kern0pt}\isaconst{sri{\isacharunderscore}{\kern0pt}tab{\isachardot}{\kern0pt}sgf{\isacharunderscore}{\kern0pt}gfix}\ \isaconst{sc{\isacharunderscore}{\kern0pt}E}\ \isavar{ar{\isacharprime}{\kern0pt}}{\isacharparenright}{\kern0pt}\ {\isacharparenleft}{\kern0pt}{\isasymlambda}{\isacharunderscore}{\kern0pt}\ {\isacharunderscore}{\kern0pt}{\isachardot}{\kern0pt}\ {\isacharbrackleft}{\kern0pt}{\isacharbrackright}{\kern0pt}{\isacharparenright}{\kern0pt}{\isacharparenright}{\kern0pt}\ {\isacharparenleft}{\kern0pt}\isaconst{rku{\isacharunderscore}{\kern0pt}ren}\ {\isacharparenleft}{\kern0pt}\isaconst{sri{\isacharunderscore}{\kern0pt}tw}\ \isaconst{sc{\isacharunderscore}{\kern0pt}E}\ {\isacharparenleft}{\kern0pt}\isaconst{sc{\isacharunderscore}{\kern0pt}G}\ \isavar{A}{\isacharparenright}{\kern0pt}\ \isaconst{sc{\isacharunderscore}{\kern0pt}vd}{\isacharparenright}{\kern0pt}\ {\isacharbar}{\kern0pt}{\isacharbackquote}{\kern0pt}{\isacharbar}{\kern0pt}\ \isavar{{\isasymGamma}}{\isacharparenright}{\kern0pt}\ {\isacharparenleft}{\kern0pt}\isaconst{rku{\isacharunderscore}{\kern0pt}ren}\ {\isacharparenleft}{\kern0pt}\isaconst{sri{\isacharunderscore}{\kern0pt}tw}\ \isaconst{sc{\isacharunderscore}{\kern0pt}E}\ {\isacharparenleft}{\kern0pt}\isaconst{sc{\isacharunderscore}{\kern0pt}G}\ \isavar{A}{\isacharparenright}{\kern0pt}\ \isaconst{sc{\isacharunderscore}{\kern0pt}vd}{\isacharparenright}{\kern0pt}\ \isavar{c}{\isacharparenright}{\kern0pt}\isasep\isanewline
}%
\SNIP{SIGA-Paper-Statements:thm:sc-extension-2}{%
{\isasymlbrakk}\isaconst{sri{\isacharunderscore}{\kern0pt}ord}\ \isavar{sR}{\isacharsemicolon}{\kern0pt}\ \isaconst{sri{\isacharunderscore}{\kern0pt}tab}\ \isavar{slt{\isacharprime}{\kern0pt}}\ \isavar{sR{\isacharprime}{\kern0pt}}\ \isaconst{sc{\isacharunderscore}{\kern0pt}E}\ \isavar{ar{\isacharprime}{\kern0pt}}\ \isavar{lv{\isacharprime}{\kern0pt}}\ \isavar{ante{\isacharprime}{\kern0pt}}{\isacharsemicolon}{\kern0pt}\ {\isasymAnd}\isabound{k}{\isachardot}{\kern0pt}\ \isabound{k}\ {\isasymin}\ \isaconst{sc{\isacharunderscore}{\kern0pt}G}\ \isavar{A}\ {\isasymLongrightarrow}\ \isavar{ar{\isacharprime}{\kern0pt}}\ \isabound{k}\ {\isacharequal}{\kern0pt}\ \isaconst{sc{\isacharunderscore}{\kern0pt}ar}\ \isabound{k}{\isacharsemicolon}{\kern0pt}\ {\isasymAnd}\isabound{k}\ \isabound{ts}{\isachardot}{\kern0pt}\ {\isasymlbrakk}\isabound{k}\ {\isasymin}\ \isaconst{sc{\isacharunderscore}{\kern0pt}G}\ \isavar{A}{\isacharsemicolon}{\kern0pt}\ \isaconst{length}\ \isabound{ts}\ {\isacharequal}{\kern0pt}\ \isaconst{sc{\isacharunderscore}{\kern0pt}ar}\ \isabound{k}{\isasymrbrakk}\ {\isasymLongrightarrow}\ \isavar{ante{\isacharprime}{\kern0pt}}\ \isabound{k}\ \isabound{ts}\ {\isacharequal}{\kern0pt}\ \isaconst{sc{\isacharunderscore}{\kern0pt}ante}\ \isavar{A}\ \isavar{sR}\ \isabound{k}\ \isabound{ts}{\isacharsemicolon}{\kern0pt}\ \isaconst{prf{\isacharunderscore}{\kern0pt}derives{\isachardot}{\kern0pt}entails}\ {\isacharparenleft}{\kern0pt}\isaconst{sri{\isacharunderscore}{\kern0pt}host{\isachardot}{\kern0pt}sri{\isacharunderscore}{\kern0pt}derives}\ \isaconst{sc{\isacharunderscore}{\kern0pt}E}\ \isaconst{sc{\isacharunderscore}{\kern0pt}ar}\ {\isacharparenleft}{\kern0pt}\isaconst{sc{\isacharunderscore}{\kern0pt}ante}\ \isavar{A}\ \isavar{sR}{\isacharparenright}{\kern0pt}\ {\isacharparenleft}{\kern0pt}\isaconst{sri{\isacharunderscore}{\kern0pt}tab{\isachardot}{\kern0pt}sgf{\isacharunderscore}{\kern0pt}gfix}\ \isaconst{sc{\isacharunderscore}{\kern0pt}E}\ \isaconst{sc{\isacharunderscore}{\kern0pt}ar}{\isacharparenright}{\kern0pt}\ {\isacharparenleft}{\kern0pt}{\isasymlambda}{\isacharunderscore}{\kern0pt}\ {\isacharunderscore}{\kern0pt}{\isachardot}{\kern0pt}\ {\isacharbrackleft}{\kern0pt}{\isacharbrackright}{\kern0pt}{\isacharparenright}{\kern0pt}{\isacharparenright}{\kern0pt}\ \isavar{{\isasymGamma}}\ \isavar{c}{\isacharsemicolon}{\kern0pt}\ {\isasymforall}\isabound{t}{\isacharbar}{\kern0pt}{\isasymin}{\isacharbar}{\kern0pt}\isavar{{\isasymGamma}}{\isachardot}{\kern0pt}\ \isaconst{sri{\isacharunderscore}{\kern0pt}ok}\ \isaconst{sc{\isacharunderscore}{\kern0pt}E}\ {\isacharparenleft}{\kern0pt}{\isasymlambda}\isabound{j}{\isachardot}{\kern0pt}\ \isabound{j}\ {\isasymin}\ \isaconst{sc{\isacharunderscore}{\kern0pt}G}\ \isavar{A}{\isacharparenright}{\kern0pt}\ \isabound{t}{\isacharsemicolon}{\kern0pt}\ \isaconst{sri{\isacharunderscore}{\kern0pt}ok}\ \isaconst{sc{\isacharunderscore}{\kern0pt}E}\ {\isacharparenleft}{\kern0pt}{\isasymlambda}\isabound{j}{\isachardot}{\kern0pt}\ \isabound{j}\ {\isasymin}\ \isaconst{sc{\isacharunderscore}{\kern0pt}G}\ \isavar{A}{\isacharparenright}{\kern0pt}\ \isavar{c}{\isasymrbrakk}\ {\isasymLongrightarrow}\ \isaconst{prf{\isacharunderscore}{\kern0pt}derives{\isachardot}{\kern0pt}entails}\ {\isacharparenleft}{\kern0pt}\isaconst{sri{\isacharunderscore}{\kern0pt}host{\isachardot}{\kern0pt}sri{\isacharunderscore}{\kern0pt}derives}\ \isaconst{sc{\isacharunderscore}{\kern0pt}E}\ \isavar{ar{\isacharprime}{\kern0pt}}\ \isavar{ante{\isacharprime}{\kern0pt}}\ {\isacharparenleft}{\kern0pt}\isaconst{sri{\isacharunderscore}{\kern0pt}tab{\isachardot}{\kern0pt}sgf{\isacharunderscore}{\kern0pt}gfix}\ \isaconst{sc{\isacharunderscore}{\kern0pt}E}\ \isavar{ar{\isacharprime}{\kern0pt}}{\isacharparenright}{\kern0pt}\ {\isacharparenleft}{\kern0pt}{\isasymlambda}{\isacharunderscore}{\kern0pt}\ {\isacharunderscore}{\kern0pt}{\isachardot}{\kern0pt}\ {\isacharbrackleft}{\kern0pt}{\isacharbrackright}{\kern0pt}{\isacharparenright}{\kern0pt}{\isacharparenright}{\kern0pt}\ \isavar{{\isasymGamma}}\ \isavar{c}}%
}%
\SNIP{SIGA-Paper-Statements:thm:scl-WF-gamma0-0}{%
\isakeywordONE{thm}\isamarkupfalse%
\ scl{\isacharunderscore}{\kern0pt}WF{\isacharunderscore}{\kern0pt}gamma{\isadigit{0}}%
\isanewline%
}%
\SNIP{SIGA-Paper-Statements:thm:scl-WF-gamma0-1}{%
\isa{\isaconst{prf{\isacharunderscore}{\kern0pt}derives{\isachardot}{\kern0pt}entails}\ {\isacharparenleft}{\kern0pt}\isaconst{sri{\isacharunderscore}{\kern0pt}host{\isachardot}{\kern0pt}sri{\isacharunderscore}{\kern0pt}derives}\ \isaconst{sc{\isacharunderscore}{\kern0pt}E}\ \isaconst{sc{\isacharunderscore}{\kern0pt}ar}\ {\isacharparenleft}{\kern0pt}\isaconst{sc{\isacharunderscore}{\kern0pt}ante}\ \isaconst{sc{\isacharunderscore}{\kern0pt}A{\isadigit{0}}}\ {\isacharparenleft}{\kern0pt}\isaconst{snd}\ \isaconst{sc{\isacharunderscore}{\kern0pt}P{\isadigit{0}}}{\isacharparenright}{\kern0pt}{\isacharparenright}{\kern0pt}\ {\isacharparenleft}{\kern0pt}\isaconst{sri{\isacharunderscore}{\kern0pt}tab{\isachardot}{\kern0pt}sgf{\isacharunderscore}{\kern0pt}gfix}\ \isaconst{sc{\isacharunderscore}{\kern0pt}E}\ \isaconst{sc{\isacharunderscore}{\kern0pt}ar}{\isacharparenright}{\kern0pt}\ {\isacharparenleft}{\kern0pt}{\isasymlambda}{\isacharunderscore}{\kern0pt}\ {\isacharunderscore}{\kern0pt}{\isachardot}{\kern0pt}\ {\isacharbrackleft}{\kern0pt}{\isacharbrackright}{\kern0pt}{\isacharparenright}{\kern0pt}{\isacharparenright}{\kern0pt}\ {\isasymemptyset}\ {\isacharparenleft}{\kern0pt}\isaconst{trmWF}\ \isaconst{trmNatD}\ \isaconst{vOp}{\isacharparenright}{\kern0pt}}%
}%
\SNIP{SIGA-Paper-Statements:thm:scl-WF-bh-0}{%
\isakeywordONE{thm}\isamarkupfalse%
\ scl{\isacharunderscore}{\kern0pt}WF{\isacharunderscore}{\kern0pt}bh%
\isanewline%
}%
\SNIP{SIGA-Paper-Statements:thm:scl-WF-bh-1}{%
\isa{\isaconst{prf{\isacharunderscore}{\kern0pt}derives{\isachardot}{\kern0pt}entails}\ {\isacharparenleft}{\kern0pt}\isaconst{sri{\isacharunderscore}{\kern0pt}host{\isachardot}{\kern0pt}sri{\isacharunderscore}{\kern0pt}derives}\ \isaconst{sc{\isacharunderscore}{\kern0pt}E}\ \isaconst{sc{\isacharunderscore}{\kern0pt}ar}\ {\isacharparenleft}{\kern0pt}\isaconst{sc{\isacharunderscore}{\kern0pt}ante}\ \isaconst{sc{\isacharunderscore}{\kern0pt}A{\isadigit{0}}}\ {\isacharparenleft}{\kern0pt}\isaconst{snd}\ \isaconst{sc{\isacharunderscore}{\kern0pt}P{\isadigit{0}}}{\isacharparenright}{\kern0pt}{\isacharparenright}{\kern0pt}\ {\isacharparenleft}{\kern0pt}\isaconst{sri{\isacharunderscore}{\kern0pt}tab{\isachardot}{\kern0pt}sgf{\isacharunderscore}{\kern0pt}gfix}\ \isaconst{sc{\isacharunderscore}{\kern0pt}E}\ \isaconst{sc{\isacharunderscore}{\kern0pt}ar}{\isacharparenright}{\kern0pt}\ {\isacharparenleft}{\kern0pt}{\isasymlambda}{\isacharunderscore}{\kern0pt}\ {\isacharunderscore}{\kern0pt}{\isachardot}{\kern0pt}\ {\isacharbrackleft}{\kern0pt}{\isacharbrackright}{\kern0pt}{\isacharparenright}{\kern0pt}{\isacharparenright}{\kern0pt}\ {\isasymemptyset}\ {\isacharparenleft}{\kern0pt}\isaconst{trmWF}\ \isaconst{trmNatD}\ \isaconst{bOpC}{\isacharparenright}{\kern0pt}}%
}%
\SNIP{SIGA-Paper-Statements:thm:scl-WF-otk-0}{%
\isakeywordONE{thm}\isamarkupfalse%
\ scl{\isacharunderscore}{\kern0pt}WF{\isacharunderscore}{\kern0pt}otk%
\isanewline%
}%
\SNIP{SIGA-Paper-Statements:thm:scl-WF-otk-1}{%
\isa{{\isadigit{0}}\ {\isacharless}{\kern0pt}\ \isavar{k}\ {\isasymLongrightarrow}\ \isaconst{prf{\isacharunderscore}{\kern0pt}derives{\isachardot}{\kern0pt}entails}\ {\isacharparenleft}{\kern0pt}\isaconst{sri{\isacharunderscore}{\kern0pt}host{\isachardot}{\kern0pt}sri{\isacharunderscore}{\kern0pt}derives}\ \isaconst{sc{\isacharunderscore}{\kern0pt}E}\ \isaconst{sc{\isacharunderscore}{\kern0pt}ar}\ {\isacharparenleft}{\kern0pt}\isaconst{sc{\isacharunderscore}{\kern0pt}ante}\ \isaconst{sc{\isacharunderscore}{\kern0pt}A{\isadigit{0}}}\ {\isacharparenleft}{\kern0pt}\isaconst{snd}\ \isaconst{sc{\isacharunderscore}{\kern0pt}P{\isadigit{0}}}{\isacharparenright}{\kern0pt}{\isacharparenright}{\kern0pt}\ {\isacharparenleft}{\kern0pt}\isaconst{sri{\isacharunderscore}{\kern0pt}tab{\isachardot}{\kern0pt}sgf{\isacharunderscore}{\kern0pt}gfix}\ \isaconst{sc{\isacharunderscore}{\kern0pt}E}\ \isaconst{sc{\isacharunderscore}{\kern0pt}ar}{\isacharparenright}{\kern0pt}\ {\isacharparenleft}{\kern0pt}{\isasymlambda}{\isacharunderscore}{\kern0pt}\ {\isacharunderscore}{\kern0pt}{\isachardot}{\kern0pt}\ {\isacharbrackleft}{\kern0pt}{\isacharbrackright}{\kern0pt}{\isacharparenright}{\kern0pt}{\isacharparenright}{\kern0pt}\ {\isasymemptyset}\ {\isacharparenleft}{\kern0pt}\isaconst{trmWF}\ \isaconst{trmNatD}\ {\isacharparenleft}{\kern0pt}\isaconst{oOpCK}\ \isavar{k}{\isacharparenright}{\kern0pt}{\isacharparenright}{\kern0pt}}%
}%
\SNIP{SIGA-Paper-Statements:thm:scl-WF-omega-P0-0}{%
\isakeywordONE{thm}\isamarkupfalse%
\ scl{\isacharunderscore}{\kern0pt}WF{\isacharunderscore}{\kern0pt}omega{\isacharunderscore}{\kern0pt}P{\isadigit{0}}%
\isanewline%
}%
\SNIP{SIGA-Paper-Statements:thm:scl-WF-omega-P0-1}{%
\isa{\isaconst{prf{\isacharunderscore}{\kern0pt}derives{\isachardot}{\kern0pt}entails}\ {\isacharparenleft}{\kern0pt}\isaconst{sri{\isacharunderscore}{\kern0pt}host{\isachardot}{\kern0pt}sri{\isacharunderscore}{\kern0pt}derives}\ \isaconst{sc{\isacharunderscore}{\kern0pt}E}\ \isaconst{sc{\isacharunderscore}{\kern0pt}ar}\ {\isacharparenleft}{\kern0pt}\isaconst{sc{\isacharunderscore}{\kern0pt}ante}\ \isaconst{sc{\isacharunderscore}{\kern0pt}A{\isadigit{0}}}\ {\isacharparenleft}{\kern0pt}\isaconst{snd}\ \isaconst{sc{\isacharunderscore}{\kern0pt}P{\isadigit{0}}}{\isacharparenright}{\kern0pt}{\isacharparenright}{\kern0pt}\ {\isacharparenleft}{\kern0pt}\isaconst{sri{\isacharunderscore}{\kern0pt}tab{\isachardot}{\kern0pt}sgf{\isacharunderscore}{\kern0pt}gfix}\ \isaconst{sc{\isacharunderscore}{\kern0pt}E}\ \isaconst{sc{\isacharunderscore}{\kern0pt}ar}{\isacharparenright}{\kern0pt}\ {\isacharparenleft}{\kern0pt}{\isasymlambda}{\isacharunderscore}{\kern0pt}\ {\isacharunderscore}{\kern0pt}{\isachardot}{\kern0pt}\ {\isacharbrackleft}{\kern0pt}{\isacharbrackright}{\kern0pt}{\isacharparenright}{\kern0pt}{\isacharparenright}{\kern0pt}\ {\isasymemptyset}\ {\isacharparenleft}{\kern0pt}\isaconst{trmWF}\ \isaconst{trmNatD}\ \isaconst{oOpC}{\isacharparenright}{\kern0pt}}%
}%
\SNIP{SIGA-Paper-Statements:thm:scc-ConIGA-0}{%
\isakeywordONE{thm}\isamarkupfalse%
\ scc{\isacharunderscore}{\kern0pt}ConIGA%
\isanewline%
}%
\SNIP{SIGA-Paper-Statements:thm:scc-ConIGA-1}{%
\isa{\isaconst{prf{\isacharunderscore}{\kern0pt}derives{\isachardot}{\kern0pt}entails}\ {\isacharparenleft}{\kern0pt}\isaconst{sri{\isacharunderscore}{\kern0pt}host{\isachardot}{\kern0pt}sri{\isacharunderscore}{\kern0pt}derives}\ \isaconst{sc{\isacharunderscore}{\kern0pt}E}\ \isaconst{sc{\isacharunderscore}{\kern0pt}ar}\ {\isacharparenleft}{\kern0pt}\isaconst{sc{\isacharunderscore}{\kern0pt}ante}\ \isaconst{sc{\isacharunderscore}{\kern0pt}A{\isadigit{0}}}\ {\isacharparenleft}{\kern0pt}\isaconst{snd}\ \isaconst{sc{\isacharunderscore}{\kern0pt}P{\isadigit{0}}}{\isacharparenright}{\kern0pt}{\isacharparenright}{\kern0pt}\ {\isacharparenleft}{\kern0pt}\isaconst{sri{\isacharunderscore}{\kern0pt}tab{\isachardot}{\kern0pt}sgf{\isacharunderscore}{\kern0pt}gfix}\ \isaconst{sc{\isacharunderscore}{\kern0pt}E}\ \isaconst{sc{\isacharunderscore}{\kern0pt}ar}{\isacharparenright}{\kern0pt}\ {\isacharparenleft}{\kern0pt}{\isasymlambda}{\isacharunderscore}{\kern0pt}\ {\isacharunderscore}{\kern0pt}{\isachardot}{\kern0pt}\ {\isacharbrackleft}{\kern0pt}{\isacharbrackright}{\kern0pt}{\isacharparenright}{\kern0pt}{\isacharparenright}{\kern0pt}\ {\isasymemptyset}\ \isaconst{ConIGA}}%
}%
\SNIP{SIGA-Paper-Statements:thm:scc-separation-0}{%
\isakeywordONE{thm}\isamarkupfalse%
\ scc{\isacharunderscore}{\kern0pt}separation%
\isanewline%
}%
\SNIP{SIGA-Paper-Statements:thm:scc-separation-1}{%
\isa{\isaconst{prf{\isacharunderscore}{\kern0pt}derives{\isachardot}{\kern0pt}entails}\ {\isacharparenleft}{\kern0pt}\isaconst{sri{\isacharunderscore}{\kern0pt}host{\isachardot}{\kern0pt}sri{\isacharunderscore}{\kern0pt}derives}\ \isaconst{sc{\isacharunderscore}{\kern0pt}E}\ \isaconst{sc{\isacharunderscore}{\kern0pt}ar}\ {\isacharparenleft}{\kern0pt}\isaconst{sc{\isacharunderscore}{\kern0pt}ante}\ \isaconst{sc{\isacharunderscore}{\kern0pt}A{\isadigit{0}}}\ {\isacharparenleft}{\kern0pt}\isaconst{snd}\ \isaconst{sc{\isacharunderscore}{\kern0pt}P{\isadigit{0}}}{\isacharparenright}{\kern0pt}{\isacharparenright}{\kern0pt}\ {\isacharparenleft}{\kern0pt}\isaconst{sri{\isacharunderscore}{\kern0pt}tab{\isachardot}{\kern0pt}sgf{\isacharunderscore}{\kern0pt}gfix}\ \isaconst{sc{\isacharunderscore}{\kern0pt}E}\ \isaconst{sc{\isacharunderscore}{\kern0pt}ar}{\isacharparenright}{\kern0pt}\ {\isacharparenleft}{\kern0pt}{\isasymlambda}{\isacharunderscore}{\kern0pt}\ {\isacharunderscore}{\kern0pt}{\isachardot}{\kern0pt}\ {\isacharbrackleft}{\kern0pt}{\isacharbrackright}{\kern0pt}{\isacharparenright}{\kern0pt}{\isacharparenright}{\kern0pt}\ {\isasymemptyset}\ \isaconst{ConIGA}\ {\isasymand}\ {\isasymnot}\ \isaconst{prf{\isacharunderscore}{\kern0pt}derives{\isachardot}{\kern0pt}entails}\ \isaconst{gi{\isachardot}{\kern0pt}derives}\ {\isasymemptyset}\ \isaconst{ConIGA}\ {\isasymand}\ {\isacharparenleft}{\kern0pt}{\isasymforall}\isabound{{\isasymGamma}}\ \isabound{c}{\isachardot}{\kern0pt}\ \isaconst{prf{\isacharunderscore}{\kern0pt}derives{\isachardot}{\kern0pt}entails}\ \isaconst{gi{\isachardot}{\kern0pt}derives}\ \isabound{{\isasymGamma}}\ \isabound{c}\ {\isasymlongrightarrow}\ \isaconst{prf{\isacharunderscore}{\kern0pt}derives{\isachardot}{\kern0pt}entails}\ {\isacharparenleft}{\kern0pt}\isaconst{sri{\isacharunderscore}{\kern0pt}host{\isachardot}{\kern0pt}sri{\isacharunderscore}{\kern0pt}derives}\ \isaconst{sc{\isacharunderscore}{\kern0pt}E}\ \isaconst{sc{\isacharunderscore}{\kern0pt}ar}\ {\isacharparenleft}{\kern0pt}\isaconst{sc{\isacharunderscore}{\kern0pt}ante}\ \isaconst{sc{\isacharunderscore}{\kern0pt}A{\isadigit{0}}}\ {\isacharparenleft}{\kern0pt}\isaconst{snd}\ \isaconst{sc{\isacharunderscore}{\kern0pt}P{\isadigit{0}}}{\isacharparenright}{\kern0pt}{\isacharparenright}{\kern0pt}\ {\isacharparenleft}{\kern0pt}\isaconst{sri{\isacharunderscore}{\kern0pt}tab{\isachardot}{\kern0pt}sgf{\isacharunderscore}{\kern0pt}gfix}\ \isaconst{sc{\isacharunderscore}{\kern0pt}E}\ \isaconst{sc{\isacharunderscore}{\kern0pt}ar}{\isacharparenright}{\kern0pt}\ {\isacharparenleft}{\kern0pt}{\isasymlambda}{\isacharunderscore}{\kern0pt}\ {\isacharunderscore}{\kern0pt}{\isachardot}{\kern0pt}\ {\isacharbrackleft}{\kern0pt}{\isacharbrackright}{\kern0pt}{\isacharparenright}{\kern0pt}{\isacharparenright}{\kern0pt}\ \isabound{{\isasymGamma}}\ \isabound{c}{\isacharparenright}{\kern0pt}}%
}%
\SNIP{SIGA-Paper-Statements:thm:scq-acc-all-0}{%
\isakeywordONE{thm}\isamarkupfalse%
\ scq{\isacharunderscore}{\kern0pt}acc{\isacharunderscore}{\kern0pt}all%
\isanewline%
}%
\SNIP{SIGA-Paper-Statements:thm:scq-acc-all-1}{%
\isa{\isaconst{prf{\isacharunderscore}{\kern0pt}derives{\isachardot}{\kern0pt}entails}\ {\isacharparenleft}{\kern0pt}\isaconst{sri{\isacharunderscore}{\kern0pt}host{\isachardot}{\kern0pt}sri{\isacharunderscore}{\kern0pt}derives}\ \isaconst{sc{\isacharunderscore}{\kern0pt}E}\ \isaconst{sc{\isacharunderscore}{\kern0pt}ar}\ {\isacharparenleft}{\kern0pt}\isaconst{sc{\isacharunderscore}{\kern0pt}ante}\ \isaconst{sc{\isacharunderscore}{\kern0pt}AQ}\ \isaconst{sc{\isacharunderscore}{\kern0pt}RQ}{\isacharparenright}{\kern0pt}\ {\isacharparenleft}{\kern0pt}\isaconst{sri{\isacharunderscore}{\kern0pt}tab{\isachardot}{\kern0pt}sgf{\isacharunderscore}{\kern0pt}gfix}\ \isaconst{sc{\isacharunderscore}{\kern0pt}E}\ \isaconst{sc{\isacharunderscore}{\kern0pt}ar}{\isacharparenright}{\kern0pt}\ {\isacharparenleft}{\kern0pt}{\isasymlambda}{\isacharunderscore}{\kern0pt}\ {\isacharunderscore}{\kern0pt}{\isachardot}{\kern0pt}\ {\isacharbrackleft}{\kern0pt}{\isacharbrackright}{\kern0pt}{\isacharparenright}{\kern0pt}{\isacharparenright}{\kern0pt}\ {\isasymemptyset}\ {\isacharparenleft}{\kern0pt}\isactrlbold A\ \isactrlbold {\isasymcdot}\ {\isacharparenleft}{\kern0pt}\isactrlbold {\isasymlambda}\isaconst{sri{\isacharunderscore}{\kern0pt}acc}\ {\isacharparenleft}{\kern0pt}\isaconst{pkR}\ {\isacharparenleft}{\kern0pt}\isaconst{pjLtIdx}\ \isaconst{otqVIdx}\ \isaconst{otq{\isadigit{3}}Idx}{\isacharparenright}{\kern0pt}{\isacharparenright}{\kern0pt}\ \isactrlbold {\isasymcdot}\ \isactrlbold v\isactrlsub {\isadigit{0}}{\isacharparenright}{\kern0pt}{\isacharparenright}{\kern0pt}}%
}%
\SNIP{SIGA-Paper-Statements:context:rga+24-0}{%
\isakeywordONE{context}\isamarkupfalse%
\ rga%
}%
\SNIP{SIGA-Paper-Statements:thm:sct-derives-def-0}{%
\isakeywordONE{thm}\isamarkupfalse%
\ sct{\isacharunderscore}{\kern0pt}derives{\isacharunderscore}{\kern0pt}def%
\isanewline%
}%
\SNIP{SIGA-Paper-Statements:thm:sct-derives-def-1}{%
\isa{\isaconst{sct{\isacharunderscore}{\kern0pt}derives}\ \isavar{E}\ \isavar{ar}\ \isavar{ante}\ \isavar{X}\ \isavar{bnd}\ \isavar{P}\ \isavar{{\isasymGamma}}\ \isavar{c}\ {\isacharequal}{\kern0pt}\ {\isacharparenleft}{\kern0pt}\isavar{P}\ {\isasymD}{\isasymlbrakk}\isavar{{\isasymGamma}}\ {\isasymturnstile}\ \isavar{c}{\isasymrbrakk}\ {\isasymor}\ \isaconst{sct{\isacharunderscore}{\kern0pt}wrows}\ \isavar{E}\ \isavar{P}\ \isavar{{\isasymGamma}}\ \isavar{c}\ {\isasymor}\ \isaconst{sct{\isacharunderscore}{\kern0pt}nind}\ \isavar{E}\ \isavar{P}\ \isavar{{\isasymGamma}}\ \isavar{c}\ {\isasymor}\ \isaconst{sct{\isacharunderscore}{\kern0pt}IB}\ \isavar{E}\ \isavar{ar}\ \isavar{ante}\ \isavar{bnd}\ \isavar{P}\ \isavar{{\isasymGamma}}\ \isavar{c}\ {\isasymor}\ \isaconst{sct{\isacharunderscore}{\kern0pt}E}\ \isavar{E}\ \isavar{ar}\ \isavar{ante}\ \isavar{P}\ \isavar{{\isasymGamma}}\ \isavar{c}\ {\isasymor}\ \isavar{X}\ \isavar{P}\ \isavar{{\isasymGamma}}\ \isavar{c}{\isacharparenright}{\kern0pt}}%
}%
\SNIP{SIGA-Paper-Statements:context:sri-host+3-0}{%
\isakeywordONE{context}\isamarkupfalse%
\ sri{\isacharunderscore}{\kern0pt}host%
}%
\SNIP{SIGA-Paper-Statements:thm:sct-rows-eq-0}{%
\isakeywordONE{thm}\isamarkupfalse%
\ sct{\isacharunderscore}{\kern0pt}rows{\isacharunderscore}{\kern0pt}eq%
\isanewline%
}%
\SNIP{SIGA-Paper-Statements:thm:sct-rows-eq-1}{%
\isa{\isaconst{sri{\isacharunderscore}{\kern0pt}derives}\ {\isacharequal}{\kern0pt}\ \isaconst{sct{\isacharunderscore}{\kern0pt}derives}\ \isafree{E}\ \isafree{ar}\ \isafree{ante}\ \isafree{X}\ \isafree{bnd}}%
}%
\SNIP{SIGA-Paper-Statements:context:rga+25-0}{%
\isakeywordONE{context}\isamarkupfalse%
\ rga%
}%
\SNIP{SIGA-Paper-Statements:thm:sct-ante-def-0}{%
\isakeywordONE{thm}\isamarkupfalse%
\ sct{\isacharunderscore}{\kern0pt}ante{\isacharunderscore}{\kern0pt}def%
\isanewline%
}%
\SNIP{SIGA-Paper-Statements:thm:sct-ante-def-1}{%
\isa{\isaconst{sct{\isacharunderscore}{\kern0pt}ante}\ \isavar{k}\ \isavar{ts}\ {\isasymequiv}\ \isaconst{sri{\isacharunderscore}{\kern0pt}tab{\isachardot}{\kern0pt}sri{\isacharunderscore}{\kern0pt}F}\ {\isadigit{1}}{\isadigit{0}}\ \isavar{ts}\ {\isacharparenleft}{\kern0pt}\isactrlbold {\isadigit{0}}\ \isactrlbold {\isacharequal}{\kern0pt}\ \isactrlbold n{\isadigit{1}}{\isacharparenright}{\kern0pt}}%
}%
\SNIP{SIGA-Paper-Statements:thm:sct-gd-curry-0}{%
\isakeywordONE{thm}\isamarkupfalse%
\ sct{\isacharunderscore}{\kern0pt}gd{\isacharunderscore}{\kern0pt}curry%
\isanewline%
}%
\SNIP{SIGA-Paper-Statements:thm:sct-gd-curry-1}{%
\isa{\isaconst{prf{\isacharunderscore}{\kern0pt}derives{\isachardot}{\kern0pt}entails}\ {\isacharparenleft}{\kern0pt}\isaconst{sct{\isacharunderscore}{\kern0pt}derives}\ {\isacharbraceleft}{\kern0pt}{\isadigit{1}}{\isadigit{0}}{\isacharbraceright}{\kern0pt}\ {\isacharparenleft}{\kern0pt}{\isasymlambda}{\isacharunderscore}{\kern0pt}{\isachardot}{\kern0pt}\ {\isadigit{1}}{\isacharparenright}{\kern0pt}\ \isaconst{sct{\isacharunderscore}{\kern0pt}ante}\ \isaconst{sri{\isacharunderscore}{\kern0pt}noX}\ {\isacharparenleft}{\kern0pt}{\isasymlambda}{\isacharunderscore}{\kern0pt}\ {\isacharunderscore}{\kern0pt}{\isachardot}{\kern0pt}\ {\isacharbrackleft}{\kern0pt}{\isacharbrackright}{\kern0pt}{\isacharparenright}{\kern0pt}{\isacharparenright}{\kern0pt}\ {\isasymemptyset}\ {\isacharparenleft}{\kern0pt}\isactrlbold {\isadigit{0}}\ \isactrlbold {\isacharequal}{\kern0pt}\ \isactrlbold n{\isadigit{1}}{\isacharparenright}{\kern0pt}}%
}%
\SNIP{SIGA-Paper-Statements:thm:sct-not-gd-0}{%
\isakeywordONE{thm}\isamarkupfalse%
\ sct{\isacharunderscore}{\kern0pt}not{\isacharunderscore}{\kern0pt}gd%
\isanewline%
}%
\SNIP{SIGA-Paper-Statements:thm:sct-not-gd-1}{%
\isa{{\isasymnot}\ \isaconst{sri{\isacharunderscore}{\kern0pt}gd}\ \isaconst{sri{\isacharunderscore}{\kern0pt}nlt}\ \isaconst{sri{\isacharunderscore}{\kern0pt}nR}\ {\isacharbraceleft}{\kern0pt}{\isadigit{1}}{\isadigit{0}}{\isacharbraceright}{\kern0pt}\ {\isacharparenleft}{\kern0pt}{\isasymlambda}{\isacharunderscore}{\kern0pt}{\isachardot}{\kern0pt}\ {\isadigit{0}}{\isacharparenright}{\kern0pt}\ {\isacharparenleft}{\kern0pt}{\isasymlambda}{\isacharunderscore}{\kern0pt}{\isachardot}{\kern0pt}\ {\isadigit{1}}{\isacharparenright}{\kern0pt}\ {\isadigit{0}}\ {\isadigit{0}}\ {\isacharbraceleft}{\kern0pt}{\isacharbraceright}{\kern0pt}\ {\isacharbraceleft}{\kern0pt}{\isacharbraceright}{\kern0pt}\ {\isacharparenleft}{\kern0pt}\isaconst{sct{\isacharunderscore}{\kern0pt}ante}\ {\isadigit{1}}{\isadigit{0}}\ {\isacharbrackleft}{\kern0pt}\isactrlbold {\isadigit{0}}{\isacharbrackright}{\kern0pt}{\isacharparenright}{\kern0pt}}%
}%
\SNIP{SIGA-Paper-Statements:thm:sct-other-conds-0}{%
\isakeywordONE{thm}\isamarkupfalse%
\ sct{\isacharunderscore}{\kern0pt}other{\isacharunderscore}{\kern0pt}conds%
\isanewline%
}%
\SNIP{SIGA-Paper-Statements:thm:sct-other-conds-1}{%
\isa{{\isacharparenleft}{\kern0pt}{\isasymforall}\isabound{k}{\isachardot}{\kern0pt}\ \isabound{k}\ {\isasymin}\ {\isacharbraceleft}{\kern0pt}{\isadigit{1}}{\isadigit{0}}{\isacharbraceright}{\kern0pt}\ {\isasymlongrightarrow}\ {\isadigit{1}}{\isadigit{0}}\ {\isasymle}\ \isabound{k}{\isacharparenright}{\kern0pt}\ {\isasymand}\ {\isacharparenleft}{\kern0pt}{\isasymforall}\isabound{k}\ \isabound{ts}\ \isabound{{\isasymsigma}}{\isachardot}{\kern0pt}\ \isabound{k}\ {\isasymin}\ {\isacharbraceleft}{\kern0pt}{\isadigit{1}}{\isadigit{0}}{\isacharbraceright}{\kern0pt}\ {\isasymlongrightarrow}\ \isaconst{length}\ \isabound{ts}\ {\isacharequal}{\kern0pt}\ {\isadigit{1}}\ {\isasymlongrightarrow}\ \isabound{{\isasymsigma}}\ {\isasymdownharpoonleft}\ \isaconst{sct{\isacharunderscore}{\kern0pt}ante}\ \isabound{k}\ \isabound{ts}\ {\isacharequal}{\kern0pt}\ \isaconst{sct{\isacharunderscore}{\kern0pt}ante}\ \isabound{k}\ {\isacharparenleft}{\kern0pt}\isaconst{map}\ {\isacharparenleft}{\kern0pt}{\isacharparenleft}{\kern0pt}{\isasymdownharpoonleft}{\isacharparenright}{\kern0pt}\ \isabound{{\isasymsigma}}{\isacharparenright}{\kern0pt}\ \isabound{ts}{\isacharparenright}{\kern0pt}{\isacharparenright}{\kern0pt}\ {\isasymand}\ {\isacharparenleft}{\kern0pt}{\isasymforall}\isabound{k}\ \isabound{ts}{\isachardot}{\kern0pt}\ \isabound{k}\ {\isasymin}\ {\isacharbraceleft}{\kern0pt}{\isadigit{1}}{\isadigit{0}}{\isacharbraceright}{\kern0pt}\ {\isasymlongrightarrow}\ \isaconst{length}\ \isabound{ts}\ {\isacharequal}{\kern0pt}\ {\isadigit{1}}\ {\isasymlongrightarrow}\ {\isacharparenleft}{\kern0pt}{\isasymforall}\isabound{t}{\isasymin}\isaconst{set}\ \isabound{ts}{\isachardot}{\kern0pt}\ \isaconst{wftx}\ {\isacharbraceleft}{\kern0pt}{\isadigit{1}}{\isadigit{0}}{\isacharbraceright}{\kern0pt}\ \isabound{t}{\isacharparenright}{\kern0pt}\ {\isasymlongrightarrow}\ \isaconst{wftx}\ {\isacharbraceleft}{\kern0pt}{\isadigit{1}}{\isadigit{0}}{\isacharbraceright}{\kern0pt}\ {\isacharparenleft}{\kern0pt}\isaconst{sct{\isacharunderscore}{\kern0pt}ante}\ \isabound{k}\ \isabound{ts}{\isacharparenright}{\kern0pt}{\isacharparenright}{\kern0pt}\ {\isasymand}\ {\isacharparenleft}{\kern0pt}{\isasymforall}\isabound{k}{\isachardot}{\kern0pt}\ \isabound{k}\ {\isasymin}\ {\isacharbraceleft}{\kern0pt}{\isadigit{1}}{\isadigit{0}}{\isacharcolon}{\kern0pt}{\isacharcolon}{\kern0pt}\isatvar{{\isacharprime}{\kern0pt}a}{\isacharbraceright}{\kern0pt}\ {\isasymlongrightarrow}\ \isaconst{wf{\isacharunderscore}{\kern0pt}on}\ \isactrlbold {\isasymnat}\ {\isacharbraceleft}{\kern0pt}{\isacharparenleft}{\kern0pt}\isabound{x}{\isacharcomma}{\kern0pt}\ \isabound{y}{\isacharparenright}{\kern0pt}{\isachardot}{\kern0pt}\ \isabound{x}\ {\isacharless}{\kern0pt}\ \isabound{y}{\isacharbraceright}{\kern0pt}{\isacharparenright}{\kern0pt}}%
}%
\SNIP{SIGA-Paper-Statements:thm:sct-not-tab-0}{%
\isakeywordONE{thm}\isamarkupfalse%
\ sct{\isacharunderscore}{\kern0pt}not{\isacharunderscore}{\kern0pt}tab%
\isanewline%
}%
\SNIP{SIGA-Paper-Statements:thm:sct-not-tab-1}{%
\isa{{\isasymnot}\ \isaconst{sri{\isacharunderscore}{\kern0pt}tab}\ \isaconst{sri{\isacharunderscore}{\kern0pt}nlt}\ \isaconst{sri{\isacharunderscore}{\kern0pt}nR}\ {\isacharbraceleft}{\kern0pt}{\isadigit{1}}{\isadigit{0}}{\isacharbraceright}{\kern0pt}\ {\isacharparenleft}{\kern0pt}{\isasymlambda}{\isacharunderscore}{\kern0pt}{\isachardot}{\kern0pt}\ {\isadigit{1}}{\isacharparenright}{\kern0pt}\ {\isacharparenleft}{\kern0pt}{\isasymlambda}{\isacharunderscore}{\kern0pt}{\isachardot}{\kern0pt}\ {\isadigit{0}}{\isacharparenright}{\kern0pt}\ \isaconst{sct{\isacharunderscore}{\kern0pt}ante}}%
}%
\SNIP{SIGA-Paper-Statements:thm:sca-lt-def-0}{%
\isakeywordONE{thm}\isamarkupfalse%
\ sca{\isacharunderscore}{\kern0pt}lt{\isacharunderscore}{\kern0pt}def%
\isanewline%
}%
\SNIP{SIGA-Paper-Statements:thm:sca-lt-def-1}{%
\isa{\isaconst{sca{\isacharunderscore}{\kern0pt}lt}\ \isavar{r}\ \isavar{a}\ \isavar{b}\ {\isacharequal}{\kern0pt}\ {\isacharparenleft}{\kern0pt}\isavar{b}\ {\isasymnoteq}\ {\isadigit{0}}\ {\isasymand}\ {\isacharparenleft}{\kern0pt}\isavar{a}\ {\isacharequal}{\kern0pt}\ {\isadigit{0}}\ {\isasymor}\ \isavar{b}\ {\isacharless}{\kern0pt}\ \isavar{a}{\isacharparenright}{\kern0pt}{\isacharparenright}{\kern0pt}}%
}%
\SNIP{SIGA-Paper-Statements:thm:sca-not-wf-0}{%
\isakeywordONE{thm}\isamarkupfalse%
\ sca{\isacharunderscore}{\kern0pt}not{\isacharunderscore}{\kern0pt}wf%
\isanewline%
}%
\SNIP{SIGA-Paper-Statements:thm:sca-not-wf-1}{%
\isa{{\isasymnot}\ \isaconst{wf{\isacharunderscore}{\kern0pt}on}\ \isactrlbold {\isasymnat}\ {\isacharbraceleft}{\kern0pt}{\isacharparenleft}{\kern0pt}\isabound{x}{\isacharcomma}{\kern0pt}\ \isabound{y}{\isacharparenright}{\kern0pt}{\isachardot}{\kern0pt}\ \isaconst{sca{\isacharunderscore}{\kern0pt}lt}\ \isavar{r}\ \isabound{x}\ \isabound{y}{\isacharbraceright}{\kern0pt}}%
}%
\SNIP{SIGA-Paper-Statements:context:rga+26-0}{%
\isakeywordONE{context}\isamarkupfalse%
\ rga%
}%
\SNIP{SIGA-Paper-Statements:thm:sca-Q-def-0}{%
\isakeywordONE{thm}\isamarkupfalse%
\ sca{\isacharunderscore}{\kern0pt}Q{\isacharunderscore}{\kern0pt}def%
\isanewline%
}%
\SNIP{SIGA-Paper-Statements:thm:sca-Q-def-1}{%
\isa{\isaconst{sca{\isacharunderscore}{\kern0pt}Q}\ {\isasymequiv}\ \isactrlbold {\isasymlambda}{\isacharparenleft}{\kern0pt}\isactrlbold {\isasymlambda}\isaconst{sca{\isacharunderscore}{\kern0pt}B}\ {\isacharparenleft}{\kern0pt}\isaconst{trmVar}\ {\isadigit{1}}{\isacharparenright}{\kern0pt}\ \isactrlbold v\isactrlsub {\isadigit{0}}{\isacharparenright}{\kern0pt}}%
}%
\SNIP{SIGA-Paper-Statements:thm:sca-B-def-0}{%
\isakeywordONE{thm}\isamarkupfalse%
\ sca{\isacharunderscore}{\kern0pt}B{\isacharunderscore}{\kern0pt}def%
\isanewline%
}%
\SNIP{SIGA-Paper-Statements:thm:sca-B-def-1}{%
\isa{\isaconst{sca{\isacharunderscore}{\kern0pt}B}\ \isavar{a}\ \isavar{b}\ {\isasymequiv}\ \isactrlbold {\isasymnot}\isavar{b}\ \isactrlbold {\isacharequal}{\kern0pt}\ \isactrlbold {\isadigit{0}}\ \isactrlbold {\isasymand}\ {\isacharparenleft}{\kern0pt}\isavar{a}\ \isactrlbold {\isacharequal}{\kern0pt}\ \isactrlbold {\isadigit{0}}\ \isactrlbold {\isasymor}\ \isactrlbold {\isasymnot}\isaconst{gapSub}\ \isavar{a}\ \isavar{b}\ \isactrlbold {\isacharequal}{\kern0pt}\ \isactrlbold {\isadigit{0}}{\isacharparenright}{\kern0pt}}%
}%
\SNIP{SIGA-Paper-Statements:thm:sca-body-def-0}{%
\isakeywordONE{thm}\isamarkupfalse%
\ sca{\isacharunderscore}{\kern0pt}body{\isacharunderscore}{\kern0pt}def%
\isanewline%
}%
\SNIP{SIGA-Paper-Statements:thm:sca-body-def-1}{%
\isa{\isaconst{sca{\isacharunderscore}{\kern0pt}body}\ \isavar{t}\ {\isasymequiv}\ \isactrlbold {\isasymnot}\isaconst{sca{\isacharunderscore}{\kern0pt}Q}\ \isactrlbold {\isasymcdot}\ \isactrlbold v\isactrlsub {\isadigit{0}}\ \isactrlbold {\isasymcdot}\ {\isacharparenleft}{\kern0pt}{\isasymupharpoonleft}\isavar{t}{\isacharparenright}{\kern0pt}\ \isactrlbold {\isasymor}\ \isactrlbold v\isactrlsub {\isadigit{0}}\ \isactrlbold {\isacharequal}{\kern0pt}\ \isactrlbold {\isadigit{0}}\ \isactrlbold {\isasymor}\ \isaconst{sri{\isacharunderscore}{\kern0pt}tab{\isachardot}{\kern0pt}sri{\isacharunderscore}{\kern0pt}F}\ {\isadigit{1}}{\isadigit{0}}\ {\isacharbrackleft}{\kern0pt}\isactrlbold v\isactrlsub {\isadigit{0}}{\isacharbrackright}{\kern0pt}\ {\isacharparenleft}{\kern0pt}\isactrlbold {\isadigit{0}}\ \isactrlbold {\isacharequal}{\kern0pt}\ \isactrlbold n{\isadigit{1}}{\isacharparenright}{\kern0pt}}%
}%
\SNIP{SIGA-Paper-Statements:thm:sca-ante-def-0}{%
\isakeywordONE{thm}\isamarkupfalse%
\ sca{\isacharunderscore}{\kern0pt}ante{\isacharunderscore}{\kern0pt}def%
\isanewline%
}%
\SNIP{SIGA-Paper-Statements:thm:sca-ante-def-1}{%
\isa{\isaconst{sca{\isacharunderscore}{\kern0pt}ante}\ \isavar{k}\ \isavar{ts}\ {\isasymequiv}\ \isactrlbold A\ \isactrlbold {\isasymcdot}\ {\isacharparenleft}{\kern0pt}\isactrlbold {\isasymlambda}\isaconst{sca{\isacharunderscore}{\kern0pt}body}\ {\isacharparenleft}{\kern0pt}\isaconst{hd}\ \isavar{ts}{\isacharparenright}{\kern0pt}{\isacharparenright}{\kern0pt}}%
}%
\SNIP{SIGA-Paper-Statements:thm:sca-ordv-0}{%
\isakeywordONE{thm}\isamarkupfalse%
\ sca{\isacharunderscore}{\kern0pt}ordv%
\isanewline%
}%
\SNIP{SIGA-Paper-Statements:thm:sca-ordv-1}{%
\isa{\isaconst{sri{\isacharunderscore}{\kern0pt}ordv}\ \isaconst{sca{\isacharunderscore}{\kern0pt}lt}\ {\isacharparenleft}{\kern0pt}{\isasymlambda}{\isacharunderscore}{\kern0pt}{\isachardot}{\kern0pt}\ \isaconst{sca{\isacharunderscore}{\kern0pt}Q}{\isacharparenright}{\kern0pt}}%
}%
\SNIP{SIGA-Paper-Statements:thm:sca-gd-0}{%
\isakeywordONE{thm}\isamarkupfalse%
\ sca{\isacharunderscore}{\kern0pt}gd%
\isanewline%
}%
\SNIP{SIGA-Paper-Statements:thm:sca-gd-1}{%
\isa{\isaconst{sri{\isacharunderscore}{\kern0pt}gd}\ \isavar{slt}\ {\isacharparenleft}{\kern0pt}{\isasymlambda}{\isacharunderscore}{\kern0pt}{\isachardot}{\kern0pt}\ \isaconst{sca{\isacharunderscore}{\kern0pt}Q}{\isacharparenright}{\kern0pt}\ {\isacharbraceleft}{\kern0pt}{\isadigit{1}}{\isadigit{0}}{\isacharbraceright}{\kern0pt}\ {\isacharparenleft}{\kern0pt}{\isasymlambda}{\isacharunderscore}{\kern0pt}{\isachardot}{\kern0pt}\ {\isadigit{0}}{\isacharparenright}{\kern0pt}\ {\isacharparenleft}{\kern0pt}{\isasymlambda}{\isacharunderscore}{\kern0pt}{\isachardot}{\kern0pt}\ {\isadigit{1}}{\isacharparenright}{\kern0pt}\ {\isadigit{0}}\ \isavar{{\isasymbeta}}\ {\isacharbraceleft}{\kern0pt}{\isacharbraceright}{\kern0pt}\ {\isacharbraceleft}{\kern0pt}{\isacharbraceright}{\kern0pt}\ {\isacharparenleft}{\kern0pt}\isaconst{sca{\isacharunderscore}{\kern0pt}ante}\ {\isadigit{1}}{\isadigit{0}}\ {\isacharbrackleft}{\kern0pt}\isactrlbold n\isavar{{\isasymbeta}}{\isacharbrackright}{\kern0pt}{\isacharparenright}{\kern0pt}}%
}%
\SNIP{SIGA-Paper-Statements:thm:sca-other-conds-0}{%
\isakeywordONE{thm}\isamarkupfalse%
\ sca{\isacharunderscore}{\kern0pt}other{\isacharunderscore}{\kern0pt}conds%
\isanewline%
}%
\SNIP{SIGA-Paper-Statements:thm:sca-other-conds-1}{%
\isa{\isaconst{sri{\isacharunderscore}{\kern0pt}ord}\ {\isacharparenleft}{\kern0pt}{\isasymlambda}{\isacharunderscore}{\kern0pt}{\isachardot}{\kern0pt}\ \isaconst{sca{\isacharunderscore}{\kern0pt}Q}{\isacharparenright}{\kern0pt}\ {\isasymand}\ {\isacharparenleft}{\kern0pt}{\isasymforall}\isabound{k}{\isachardot}{\kern0pt}\ \isabound{k}\ {\isasymin}\ {\isacharbraceleft}{\kern0pt}{\isadigit{1}}{\isadigit{0}}{\isacharbraceright}{\kern0pt}\ {\isasymlongrightarrow}\ {\isadigit{1}}{\isadigit{0}}\ {\isasymle}\ \isabound{k}{\isacharparenright}{\kern0pt}\ {\isasymand}\ {\isacharparenleft}{\kern0pt}{\isasymforall}\isabound{k}\ \isabound{ts}\ \isabound{{\isasymsigma}}{\isachardot}{\kern0pt}\ \isabound{k}\ {\isasymin}\ {\isacharbraceleft}{\kern0pt}{\isadigit{1}}{\isadigit{0}}{\isacharbraceright}{\kern0pt}\ {\isasymlongrightarrow}\ \isaconst{length}\ \isabound{ts}\ {\isacharequal}{\kern0pt}\ {\isadigit{1}}\ {\isasymlongrightarrow}\ \isabound{{\isasymsigma}}\ {\isasymdownharpoonleft}\ \isaconst{sca{\isacharunderscore}{\kern0pt}ante}\ \isabound{k}\ \isabound{ts}\ {\isacharequal}{\kern0pt}\ \isaconst{sca{\isacharunderscore}{\kern0pt}ante}\ \isabound{k}\ {\isacharparenleft}{\kern0pt}\isaconst{map}\ {\isacharparenleft}{\kern0pt}{\isacharparenleft}{\kern0pt}{\isasymdownharpoonleft}{\isacharparenright}{\kern0pt}\ \isabound{{\isasymsigma}}{\isacharparenright}{\kern0pt}\ \isabound{ts}{\isacharparenright}{\kern0pt}{\isacharparenright}{\kern0pt}\ {\isasymand}\ {\isacharparenleft}{\kern0pt}{\isasymforall}\isabound{k}\ \isabound{ts}{\isachardot}{\kern0pt}\ \isabound{k}\ {\isasymin}\ {\isacharbraceleft}{\kern0pt}{\isadigit{1}}{\isadigit{0}}{\isacharbraceright}{\kern0pt}\ {\isasymlongrightarrow}\ \isaconst{length}\ \isabound{ts}\ {\isacharequal}{\kern0pt}\ {\isadigit{1}}\ {\isasymlongrightarrow}\ {\isacharparenleft}{\kern0pt}{\isasymforall}\isabound{t}{\isasymin}\isaconst{set}\ \isabound{ts}{\isachardot}{\kern0pt}\ \isaconst{wftx}\ {\isacharbraceleft}{\kern0pt}{\isadigit{1}}{\isadigit{0}}{\isacharbraceright}{\kern0pt}\ \isabound{t}{\isacharparenright}{\kern0pt}\ {\isasymlongrightarrow}\ \isaconst{wftx}\ {\isacharbraceleft}{\kern0pt}{\isadigit{1}}{\isadigit{0}}{\isacharbraceright}{\kern0pt}\ {\isacharparenleft}{\kern0pt}\isaconst{sca{\isacharunderscore}{\kern0pt}ante}\ \isabound{k}\ \isabound{ts}{\isacharparenright}{\kern0pt}{\isacharparenright}{\kern0pt}\ {\isasymand}\ {\isacharparenleft}{\kern0pt}{\isasymforall}\isabound{slt}\ \isabound{k}\ \isabound{ns}{\isachardot}{\kern0pt}\ \isabound{k}\ {\isasymin}\ {\isacharbraceleft}{\kern0pt}{\isadigit{1}}{\isadigit{0}}{\isacharbraceright}{\kern0pt}\ {\isasymlongrightarrow}\ \isaconst{length}\ \isabound{ns}\ {\isacharequal}{\kern0pt}\ {\isadigit{1}}\ {\isasymlongrightarrow}\ \isaconst{sri{\isacharunderscore}{\kern0pt}gd}\ \isabound{slt}\ {\isacharparenleft}{\kern0pt}{\isasymlambda}{\isacharunderscore}{\kern0pt}{\isachardot}{\kern0pt}\ \isaconst{sca{\isacharunderscore}{\kern0pt}Q}{\isacharparenright}{\kern0pt}\ {\isacharbraceleft}{\kern0pt}{\isadigit{1}}{\isadigit{0}}{\isacharbraceright}{\kern0pt}\ {\isacharparenleft}{\kern0pt}{\isasymlambda}{\isacharunderscore}{\kern0pt}{\isachardot}{\kern0pt}\ {\isadigit{0}}{\isacharparenright}{\kern0pt}\ {\isacharparenleft}{\kern0pt}{\isasymlambda}{\isacharunderscore}{\kern0pt}{\isachardot}{\kern0pt}\ {\isadigit{1}}{\isacharparenright}{\kern0pt}\ {\isadigit{0}}\ {\isacharparenleft}{\kern0pt}\isaconst{hd}\ \isabound{ns}{\isacharparenright}{\kern0pt}\ {\isacharbraceleft}{\kern0pt}{\isacharbraceright}{\kern0pt}\ {\isacharbraceleft}{\kern0pt}{\isacharbraceright}{\kern0pt}\ {\isacharparenleft}{\kern0pt}\isaconst{sca{\isacharunderscore}{\kern0pt}ante}\ \isabound{k}\ {\isacharparenleft}{\kern0pt}\isaconst{map}\ \isaconst{trm{\isacharunderscore}{\kern0pt}num}\ \isabound{ns}{\isacharparenright}{\kern0pt}{\isacharparenright}{\kern0pt}{\isacharparenright}{\kern0pt}}%
}%
\SNIP{SIGA-Paper-Statements:thm:sca-not-acc-0}{%
\isakeywordONE{thm}\isamarkupfalse%
\ sca{\isacharunderscore}{\kern0pt}not{\isacharunderscore}{\kern0pt}acc%
\isanewline%
}%
\SNIP{SIGA-Paper-Statements:thm:sca-not-acc-1}{%
\isa{{\isasymnot}\ {\isacharparenleft}{\kern0pt}\isaconst{wf{\isacharunderscore}{\kern0pt}on}\ \isactrlbold {\isasymnat}\ {\isacharbraceleft}{\kern0pt}{\isacharparenleft}{\kern0pt}\isabound{x}{\isacharcomma}{\kern0pt}\ \isabound{y}{\isacharparenright}{\kern0pt}{\isachardot}{\kern0pt}\ \isaconst{sca{\isacharunderscore}{\kern0pt}lt}\ {\isadigit{0}}\ \isabound{x}\ \isabound{y}{\isacharbraceright}{\kern0pt}\ {\isasymor}\ {\isacharparenleft}{\kern0pt}{\isasymforall}\isabound{ts}{\isachardot}{\kern0pt}\ \isaconst{length}\ \isabound{ts}\ {\isacharequal}{\kern0pt}\ {\isadigit{1}}\ {\isasymlongrightarrow}\ {\isacharparenleft}{\kern0pt}{\isasymexists}\isabound{{\isasympsi}}{\isachardot}{\kern0pt}\ \isaconst{sca{\isacharunderscore}{\kern0pt}ante}\ {\isadigit{1}}{\isadigit{0}}\ \isabound{ts}\ {\isacharequal}{\kern0pt}\ \isaconst{sri{\isacharunderscore}{\kern0pt}acc}\ \isaconst{sca{\isacharunderscore}{\kern0pt}Q}\ \isactrlbold {\isasymcdot}\ \isaconst{hd}\ \isabound{ts}\ \isactrlbold {\isasymand}\ \isabound{{\isasympsi}}{\isacharparenright}{\kern0pt}{\isacharparenright}{\kern0pt}\ {\isasymor}\ {\isacharparenleft}{\kern0pt}{\isasymforall}\isabound{ns}{\isachardot}{\kern0pt}\ \isaconst{length}\ \isabound{ns}\ {\isacharequal}{\kern0pt}\ {\isadigit{1}}\ {\isasymlongrightarrow}\ \isaconst{sri{\isacharunderscore}{\kern0pt}ok}\ {\isacharbraceleft}{\kern0pt}{\isadigit{1}}{\isadigit{0}}{\isacharbraceright}{\kern0pt}\ {\isacharparenleft}{\kern0pt}{\isasymlambda}\isabound{j}{\isachardot}{\kern0pt}\ {\isadigit{0}}\ {\isacharless}{\kern0pt}\ {\isadigit{0}}{\isacharparenright}{\kern0pt}\ {\isacharparenleft}{\kern0pt}\isaconst{sca{\isacharunderscore}{\kern0pt}ante}\ {\isadigit{1}}{\isadigit{0}}\ {\isacharparenleft}{\kern0pt}\isaconst{map}\ \isaconst{trm{\isacharunderscore}{\kern0pt}num}\ \isabound{ns}{\isacharparenright}{\kern0pt}{\isacharparenright}{\kern0pt}{\isacharparenright}{\kern0pt}{\isacharparenright}{\kern0pt}}%
}%
\SNIP{SIGA-Paper-Statements:thm:sca-not-tab-0}{%
\isakeywordONE{thm}\isamarkupfalse%
\ sca{\isacharunderscore}{\kern0pt}not{\isacharunderscore}{\kern0pt}tab%
\isanewline%
}%
\SNIP{SIGA-Paper-Statements:thm:sca-not-tab-1}{%
\isa{{\isasymnot}\ \isaconst{sri{\isacharunderscore}{\kern0pt}tab}\ \isaconst{sca{\isacharunderscore}{\kern0pt}lt}\ {\isacharparenleft}{\kern0pt}{\isasymlambda}{\isacharunderscore}{\kern0pt}{\isachardot}{\kern0pt}\ \isaconst{sca{\isacharunderscore}{\kern0pt}Q}{\isacharparenright}{\kern0pt}\ {\isacharbraceleft}{\kern0pt}{\isadigit{1}}{\isadigit{0}}{\isacharbraceright}{\kern0pt}\ {\isacharparenleft}{\kern0pt}{\isasymlambda}{\isacharunderscore}{\kern0pt}{\isachardot}{\kern0pt}\ {\isadigit{1}}{\isacharparenright}{\kern0pt}\ {\isacharparenleft}{\kern0pt}{\isasymlambda}{\isacharunderscore}{\kern0pt}{\isachardot}{\kern0pt}\ {\isadigit{0}}{\isacharparenright}{\kern0pt}\ \isaconst{sca{\isacharunderscore}{\kern0pt}ante}}%
}%
\SNIP{SIGA-Paper-Statements:thm:sca-tab-iff-wf-0}{%
\isakeywordONE{thm}\isamarkupfalse%
\ sca{\isacharunderscore}{\kern0pt}tab{\isacharunderscore}{\kern0pt}iff{\isacharunderscore}{\kern0pt}wf%
\isanewline%
}%
\SNIP{SIGA-Paper-Statements:thm:sca-tab-iff-wf-1}{%
\isa{\isaconst{sri{\isacharunderscore}{\kern0pt}tab}\ \isavar{slt}\ {\isacharparenleft}{\kern0pt}{\isasymlambda}{\isacharunderscore}{\kern0pt}{\isachardot}{\kern0pt}\ \isaconst{sca{\isacharunderscore}{\kern0pt}Q}{\isacharparenright}{\kern0pt}\ {\isacharbraceleft}{\kern0pt}{\isadigit{1}}{\isadigit{0}}{\isacharbraceright}{\kern0pt}\ {\isacharparenleft}{\kern0pt}{\isasymlambda}{\isacharunderscore}{\kern0pt}{\isachardot}{\kern0pt}\ {\isadigit{1}}{\isacharparenright}{\kern0pt}\ {\isacharparenleft}{\kern0pt}{\isasymlambda}{\isacharunderscore}{\kern0pt}{\isachardot}{\kern0pt}\ {\isadigit{0}}{\isacharparenright}{\kern0pt}\ \isaconst{sca{\isacharunderscore}{\kern0pt}ante}\ {\isacharequal}{\kern0pt}\ \isaconst{wf{\isacharunderscore}{\kern0pt}on}\ \isactrlbold {\isasymnat}\ {\isacharbraceleft}{\kern0pt}{\isacharparenleft}{\kern0pt}\isabound{x}{\isacharcomma}{\kern0pt}\ \isabound{y}{\isacharparenright}{\kern0pt}{\isachardot}{\kern0pt}\ \isavar{slt}\ {\isadigit{0}}\ \isabound{x}\ \isabound{y}{\isacharbraceright}{\kern0pt}}%
}%
\SNIP{SIGA-Paper-Statements:thm:sca-yablo-0}{%
\isakeywordONE{thm}\isamarkupfalse%
\ sca{\isacharunderscore}{\kern0pt}yablo%
\isanewline%
}%
\SNIP{SIGA-Paper-Statements:thm:sca-yablo-1}{%
\isa{\isaconst{prf{\isacharunderscore}{\kern0pt}derives{\isachardot}{\kern0pt}entails}\ {\isacharparenleft}{\kern0pt}\isaconst{sct{\isacharunderscore}{\kern0pt}derives}\ {\isacharbraceleft}{\kern0pt}{\isadigit{1}}{\isadigit{0}}{\isacharbraceright}{\kern0pt}\ {\isacharparenleft}{\kern0pt}{\isasymlambda}{\isacharunderscore}{\kern0pt}{\isachardot}{\kern0pt}\ {\isadigit{1}}{\isacharparenright}{\kern0pt}\ \isaconst{sca{\isacharunderscore}{\kern0pt}ante}\ \isaconst{sri{\isacharunderscore}{\kern0pt}noX}\ {\isacharparenleft}{\kern0pt}{\isasymlambda}{\isacharunderscore}{\kern0pt}\ {\isacharunderscore}{\kern0pt}{\isachardot}{\kern0pt}\ {\isacharbrackleft}{\kern0pt}{\isacharbrackright}{\kern0pt}{\isacharparenright}{\kern0pt}{\isacharparenright}{\kern0pt}\ {\isasymemptyset}\ {\isacharparenleft}{\kern0pt}\isactrlbold {\isadigit{0}}\ \isactrlbold {\isacharequal}{\kern0pt}\ \isactrlbold n{\isadigit{1}}{\isacharparenright}{\kern0pt}}%
}%
\SNIP{SIGA-Paper-Statements:thm:sca-aux-tab-0}{%
\isakeywordONE{thm}\isamarkupfalse%
\ sca{\isacharunderscore}{\kern0pt}aux{\isacharunderscore}{\kern0pt}tab%
\isanewline%
}%
\SNIP{SIGA-Paper-Statements:thm:sca-aux-tab-1}{%
\isa{\isaconst{sri{\isacharunderscore}{\kern0pt}tab}\ \isaconst{sri{\isacharunderscore}{\kern0pt}nlt}\ {\isacharparenleft}{\kern0pt}{\isasymlambda}{\isacharunderscore}{\kern0pt}{\isachardot}{\kern0pt}\ \isaconst{sca{\isacharunderscore}{\kern0pt}Q}{\isacharparenright}{\kern0pt}\ {\isacharbraceleft}{\kern0pt}{\isadigit{1}}{\isadigit{0}}{\isacharbraceright}{\kern0pt}\ {\isacharparenleft}{\kern0pt}{\isasymlambda}{\isacharunderscore}{\kern0pt}{\isachardot}{\kern0pt}\ {\isadigit{1}}{\isacharparenright}{\kern0pt}\ {\isacharparenleft}{\kern0pt}{\isasymlambda}{\isacharunderscore}{\kern0pt}{\isachardot}{\kern0pt}\ {\isadigit{0}}{\isacharparenright}{\kern0pt}\ \isaconst{sca{\isacharunderscore}{\kern0pt}ante}}%
}%
\SNIP{SIGA-Paper-Statements:thm:sca-aux-bot-0}{%
\isakeywordONE{thm}\isamarkupfalse%
\ sca{\isacharunderscore}{\kern0pt}aux{\isacharunderscore}{\kern0pt}bot%
\isanewline%
}%
\SNIP{SIGA-Paper-Statements:thm:sca-aux-bot-1}{%
\isa{\isaconst{prf{\isacharunderscore}{\kern0pt}derives{\isachardot}{\kern0pt}entails}\ {\isacharparenleft}{\kern0pt}\isaconst{sri{\isacharunderscore}{\kern0pt}host{\isachardot}{\kern0pt}sri{\isacharunderscore}{\kern0pt}derives}\ {\isacharbraceleft}{\kern0pt}{\isadigit{1}}{\isadigit{0}}{\isacharbraceright}{\kern0pt}\ {\isacharparenleft}{\kern0pt}{\isasymlambda}{\isacharunderscore}{\kern0pt}{\isachardot}{\kern0pt}\ {\isadigit{1}}{\isacharparenright}{\kern0pt}\ \isaconst{sca{\isacharunderscore}{\kern0pt}ante}\ \isaconst{sri{\isacharunderscore}{\kern0pt}noX}\ {\isacharparenleft}{\kern0pt}{\isasymlambda}{\isacharunderscore}{\kern0pt}\ {\isacharunderscore}{\kern0pt}{\isachardot}{\kern0pt}\ {\isacharbrackleft}{\kern0pt}{\isacharbrackright}{\kern0pt}{\isacharparenright}{\kern0pt}{\isacharparenright}{\kern0pt}\ {\isasymemptyset}\ {\isacharparenleft}{\kern0pt}\isactrlbold {\isadigit{0}}\ \isactrlbold {\isacharequal}{\kern0pt}\ \isactrlbold n{\isadigit{1}}{\isacharparenright}{\kern0pt}}%
}%
\SNIP{SIGA-Paper-Statements:thm:sca-aux-not-ordv-0}{%
\isakeywordONE{thm}\isamarkupfalse%
\ sca{\isacharunderscore}{\kern0pt}aux{\isacharunderscore}{\kern0pt}not{\isacharunderscore}{\kern0pt}ordv%
\isanewline%
}%
\SNIP{SIGA-Paper-Statements:thm:sca-aux-not-ordv-1}{%
\isa{{\isasymnot}\ \isaconst{sri{\isacharunderscore}{\kern0pt}ordv}\ \isaconst{sri{\isacharunderscore}{\kern0pt}nlt}\ {\isacharparenleft}{\kern0pt}{\isasymlambda}{\isacharunderscore}{\kern0pt}{\isachardot}{\kern0pt}\ \isaconst{sca{\isacharunderscore}{\kern0pt}Q}{\isacharparenright}{\kern0pt}}%
}%
\SNIP{SIGA-Paper-Statements:thm:sca-not-tab-sound-0}{%
\isakeywordONE{thm}\isamarkupfalse%
\ sca{\isacharunderscore}{\kern0pt}not{\isacharunderscore}{\kern0pt}tab{\isacharunderscore}{\kern0pt}sound%
\isanewline%
}%
\SNIP{SIGA-Paper-Statements:thm:sca-not-tab-sound-1}{%
\isa{\isaconst{sri{\isacharunderscore}{\kern0pt}ordv}\ \isavar{slt}\ \isavar{sR}\ {\isasymLongrightarrow}\ {\isasymnot}\ \isaconst{sri{\isacharunderscore}{\kern0pt}tab}\ \isavar{slt}\ \isavar{sR}\ {\isacharbraceleft}{\kern0pt}{\isadigit{1}}{\isadigit{0}}{\isacharbraceright}{\kern0pt}\ {\isacharparenleft}{\kern0pt}{\isasymlambda}{\isacharunderscore}{\kern0pt}{\isachardot}{\kern0pt}\ {\isadigit{1}}{\isacharparenright}{\kern0pt}\ \isavar{lv}\ \isaconst{sca{\isacharunderscore}{\kern0pt}ante}}%
}%
\SNIP{SIGA-Paper-Statements:context:sgf-ex-0}{%
\isakeywordONE{context}\isamarkupfalse%
\ sgf{\isacharunderscore}{\kern0pt}ex%
}%
\SNIP{SIGA-Paper-Statements:thm:sgr-acc-ind-0}{%
\isakeywordONE{thm}\isamarkupfalse%
\ sgr{\isacharunderscore}{\kern0pt}acc{\isacharunderscore}{\kern0pt}ind%
\isanewline%
}%
\SNIP{SIGA-Paper-Statements:thm:sgr-acc-ind-1}{%
\isa{{\isasymlbrakk}\isaconst{wfcW}\ {\isacharparenleft}{\kern0pt}\isaconst{wftx}\ \isafree{E}{\isacharparenright}{\kern0pt}\ \isavar{{\isasymGamma}}{\isacharsemicolon}{\kern0pt}\ \isaconst{wftx}\ \isafree{E}\ \isavar{c}{\isacharsemicolon}{\kern0pt}\ \isavar{{\isasymGamma}}\ {\isasymturnstile}\ \isaconst{sgf{\isacharunderscore}{\kern0pt}accW}\ \isactrlbold {\isasymcdot}\ \isavar{x}{\isacharsemicolon}{\kern0pt}\ \isavar{{\isasymGamma}}\ {\isasymturnstile}\ \isavar{x}\ \isactrlbold N{\isacharsemicolon}{\kern0pt}\ {\isasymAnd}\isabound{{\isasymDelta}}\ \isabound{z}{\isachardot}{\kern0pt}\ {\isasymlbrakk}\isaconst{wfcW}\ {\isacharparenleft}{\kern0pt}\isaconst{wftx}\ \isafree{E}{\isacharparenright}{\kern0pt}\ \isabound{{\isasymDelta}}{\isacharsemicolon}{\kern0pt}\ {\isasymAnd}\isabound{{\isasymphi}}{\isachardot}{\kern0pt}\ \isavar{{\isasymGamma}}\ {\isasymturnstile}\ \isabound{{\isasymphi}}\ {\isasymLongrightarrow}\ \isabound{{\isasymDelta}}\ {\isasymturnstile}\ \isabound{{\isasymphi}}{\isacharsemicolon}{\kern0pt}\ \isaconst{wft}\ \isabound{z}{\isacharsemicolon}{\kern0pt}\ \isabound{{\isasymDelta}}\ {\isasymturnstile}\ \isabound{z}\ \isactrlbold N{\isacharsemicolon}{\kern0pt}\ \isabound{{\isasymDelta}}\ {\isasymturnstile}\ \isaconst{sgf{\isacharunderscore}{\kern0pt}accBd}\ \isabound{z}\ {\isacharparenleft}{\kern0pt}\isactrlbold {\isasymlambda}\isavar{c}{\isacharparenright}{\kern0pt}{\isasymrbrakk}\ {\isasymLongrightarrow}\ \isabound{{\isasymDelta}}\ {\isasymturnstile}\ \isaconst{bsub}\ \isabound{z}\ \isavar{c}{\isasymrbrakk}\ {\isasymLongrightarrow}\ \isavar{{\isasymGamma}}\ {\isasymturnstile}\ \isaconst{bsub}\ \isavar{x}\ \isavar{c}}%
}%
\SNIP{SIGA-Paper-Statements:thm:sgr-BdE0-0}{%
\isakeywordONE{thm}\isamarkupfalse%
\ sgr{\isacharunderscore}{\kern0pt}BdE{\isadigit{0}}%
\isanewline%
}%
\SNIP{SIGA-Paper-Statements:thm:sgr-BdE0-1}{%
\isa{{\isasymlbrakk}\isavar{{\isasymDelta}}\ {\isasymturnstile}\ \isaconst{sgf{\isacharunderscore}{\kern0pt}accBd}\ \isavar{x}\ {\isacharparenleft}{\kern0pt}\isactrlbold {\isasymlambda}\isavar{c}{\isacharparenright}{\kern0pt}{\isacharsemicolon}{\kern0pt}\ \isavar{{\isasymDelta}}\ {\isasymturnstile}\ \isavar{m}\ \isactrlbold N{\isacharsemicolon}{\kern0pt}\ \isavar{{\isasymDelta}}\ {\isasymturnstile}\ \isafree{ante}\ \isafree{k{\isadigit{0}}}\ {\isacharbrackleft}{\kern0pt}\isavar{x}{\isacharcomma}{\kern0pt}\ \isavar{m}{\isacharbrackright}{\kern0pt}{\isasymrbrakk}\ {\isasymLongrightarrow}\ \isavar{{\isasymDelta}}\ {\isasymturnstile}\ \isaconst{bsub}\ \isavar{m}\ \isavar{c}}%
}%
\SNIP{SIGA-Paper-Statements:thm:sgr-RI-to-D-0}{%
\isakeywordONE{thm}\isamarkupfalse%
\ sgr{\isacharunderscore}{\kern0pt}RI{\isacharunderscore}{\kern0pt}to{\isacharunderscore}{\kern0pt}D%
\isanewline%
}%
\SNIP{SIGA-Paper-Statements:thm:sgr-RI-to-D-1}{%
\isa{{\isasymlbrakk}\isaconst{Syntax{\isacharunderscore}{\kern0pt}Term{\isachardot}{\kern0pt}closed}\ \isavar{D}{\isacharsemicolon}{\kern0pt}\ \isaconst{wft}\ \isavar{D}{\isacharsemicolon}{\kern0pt}\ {\isasymAnd}\isabound{{\isasymDelta}}\ \isabound{y}\ \isabound{x}{\isachardot}{\kern0pt}\ {\isasymlbrakk}\isabound{{\isasymDelta}}\ {\isasymturnstile}\ \isabound{y}\ \isactrlbold N{\isacharsemicolon}{\kern0pt}\ \isabound{{\isasymDelta}}\ {\isasymturnstile}\ \isabound{x}\ \isactrlbold N{\isasymrbrakk}\ {\isasymLongrightarrow}\ \isabound{{\isasymDelta}}\ {\isasymturnstile}\ \isavar{D}\ \isactrlbold {\isasymcdot}\ \isabound{y}\ \isactrlbold {\isasymcdot}\ \isabound{x}\ \isactrlbold {\isasymor}\ \isactrlbold {\isasymnot}\isavar{D}\ \isactrlbold {\isasymcdot}\ \isabound{y}\ \isactrlbold {\isasymcdot}\ \isabound{x}{\isacharsemicolon}{\kern0pt}\ {\isasymAnd}\isabound{{\isasymDelta}}\ \isabound{x}\ \isabound{y}{\isachardot}{\kern0pt}\ {\isasymlbrakk}\isabound{{\isasymDelta}}\ {\isasymturnstile}\ \isabound{x}\ \isactrlbold N{\isacharsemicolon}{\kern0pt}\ \isabound{{\isasymDelta}}\ {\isasymturnstile}\ \isabound{y}\ \isactrlbold N{\isacharsemicolon}{\kern0pt}\ \isabound{{\isasymDelta}}\ {\isasymturnstile}\ \isavar{D}\ \isactrlbold {\isasymcdot}\ \isabound{y}\ \isactrlbold {\isasymcdot}\ \isabound{x}{\isasymrbrakk}\ {\isasymLongrightarrow}\ \isabound{{\isasymDelta}}\ {\isasymturnstile}\ \isafree{ante}\ \isafree{k{\isadigit{0}}}\ {\isacharbrackleft}{\kern0pt}\isabound{x}{\isacharcomma}{\kern0pt}\ \isabound{y}{\isacharbrackright}{\kern0pt}{\isacharsemicolon}{\kern0pt}\ \isaconst{wfcW}\ {\isacharparenleft}{\kern0pt}\isaconst{wftx}\ \isafree{E}{\isacharparenright}{\kern0pt}\ \isavar{{\isasymGamma}}{\isacharsemicolon}{\kern0pt}\ \isavar{{\isasymGamma}}\ {\isasymturnstile}\ \isaconst{sgf{\isacharunderscore}{\kern0pt}accW}\ \isactrlbold {\isasymcdot}\ \isavar{x}{\isacharsemicolon}{\kern0pt}\ \isavar{{\isasymGamma}}\ {\isasymturnstile}\ \isavar{x}\ \isactrlbold N{\isasymrbrakk}\ {\isasymLongrightarrow}\ \isavar{{\isasymGamma}}\ {\isasymturnstile}\ \isaconst{trmAcc}\ \isavar{D}\ \isactrlbold {\isasymcdot}\ \isavar{x}}%
}%
\SNIP{SIGA-Paper-Statements:thm:sgr-D-to-RI-0}{%
\isakeywordONE{thm}\isamarkupfalse%
\ sgr{\isacharunderscore}{\kern0pt}D{\isacharunderscore}{\kern0pt}to{\isacharunderscore}{\kern0pt}RI%
\isanewline%
}%
\SNIP{SIGA-Paper-Statements:thm:sgr-D-to-RI-1}{%
\isa{{\isasymlbrakk}\isaconst{Syntax{\isacharunderscore}{\kern0pt}Term{\isachardot}{\kern0pt}closed}\ \isavar{D}{\isacharsemicolon}{\kern0pt}\ \isaconst{wft}\ \isavar{D}{\isacharsemicolon}{\kern0pt}\ {\isasymAnd}\isabound{{\isasymDelta}}\ \isabound{x}\ \isabound{y}{\isachardot}{\kern0pt}\ {\isasymlbrakk}\isabound{{\isasymDelta}}\ {\isasymturnstile}\ \isabound{x}\ \isactrlbold N{\isacharsemicolon}{\kern0pt}\ \isabound{{\isasymDelta}}\ {\isasymturnstile}\ \isabound{y}\ \isactrlbold N{\isacharsemicolon}{\kern0pt}\ \isabound{{\isasymDelta}}\ {\isasymturnstile}\ \isafree{ante}\ \isafree{k{\isadigit{0}}}\ {\isacharbrackleft}{\kern0pt}\isabound{x}{\isacharcomma}{\kern0pt}\ \isabound{y}{\isacharbrackright}{\kern0pt}{\isasymrbrakk}\ {\isasymLongrightarrow}\ \isabound{{\isasymDelta}}\ {\isasymturnstile}\ \isavar{D}\ \isactrlbold {\isasymcdot}\ \isabound{y}\ \isactrlbold {\isasymcdot}\ \isabound{x}{\isacharsemicolon}{\kern0pt}\ \isaconst{wfcW}\ {\isacharparenleft}{\kern0pt}\isaconst{wftx}\ \isafree{E}{\isacharparenright}{\kern0pt}\ \isavar{{\isasymGamma}}{\isacharsemicolon}{\kern0pt}\ \isavar{{\isasymGamma}}\ {\isasymturnstile}\ \isaconst{trmAcc}\ \isavar{D}\ \isactrlbold {\isasymcdot}\ \isavar{x}{\isacharsemicolon}{\kern0pt}\ \isavar{{\isasymGamma}}\ {\isasymturnstile}\ \isavar{x}\ \isactrlbold N{\isasymrbrakk}\ {\isasymLongrightarrow}\ \isavar{{\isasymGamma}}\ {\isasymturnstile}\ \isaconst{sgf{\isacharunderscore}{\kern0pt}accW}\ \isactrlbold {\isasymcdot}\ \isavar{x}}%
}%
\SNIP{SIGA-Paper-Statements:context:rga+27-0}{%
\isakeywordONE{context}\isamarkupfalse%
\ rga%
}%
\SNIP{SIGA-Paper-Statements:thm:sgr-predR-def-0}{%
\isakeywordONE{thm}\isamarkupfalse%
\ sgr{\isacharunderscore}{\kern0pt}predR{\isacharunderscore}{\kern0pt}def%
\isanewline%
}%
\SNIP{SIGA-Paper-Statements:thm:sgr-predR-def-1}{%
\isa{\isaconst{sgr{\isacharunderscore}{\kern0pt}predR}\ {\isasymequiv}\ \isactrlbold {\isasymlambda}{\isacharparenleft}{\kern0pt}\isactrlbold {\isasymlambda}\isactrlbold S\ \isaconst{trmVar}\ {\isadigit{1}}\ \isactrlbold {\isacharequal}{\kern0pt}\ \isactrlbold v\isactrlsub {\isadigit{0}}{\isacharparenright}{\kern0pt}}%
}%
\SNIP{SIGA-Paper-Statements:thm:sgr-pred-W-iff-acc-0}{%
\isakeywordONE{thm}\isamarkupfalse%
\ sgr{\isacharunderscore}{\kern0pt}pred{\isacharunderscore}{\kern0pt}W{\isacharunderscore}{\kern0pt}iff{\isacharunderscore}{\kern0pt}acc%
\isanewline%
}%
\SNIP{SIGA-Paper-Statements:thm:sgr-pred-W-iff-acc-1}{%
\isa{{\isasymlbrakk}\isaconst{wfcW}\ {\isacharparenleft}{\kern0pt}\isaconst{wftx}\ {\isacharbraceleft}{\kern0pt}{\isadigit{1}}{\isadigit{0}}{\isacharbraceright}{\kern0pt}{\isacharparenright}{\kern0pt}\ \isavar{{\isasymGamma}}{\isacharsemicolon}{\kern0pt}\ \isaconst{prf{\isacharunderscore}{\kern0pt}derives{\isachardot}{\kern0pt}entails}\ {\isacharparenleft}{\kern0pt}\isaconst{sri{\isacharunderscore}{\kern0pt}host{\isachardot}{\kern0pt}sri{\isacharunderscore}{\kern0pt}derives}\ {\isacharbraceleft}{\kern0pt}{\isadigit{1}}{\isadigit{0}}{\isacharbraceright}{\kern0pt}\ {\isacharparenleft}{\kern0pt}{\isasymlambda}{\isacharunderscore}{\kern0pt}{\isachardot}{\kern0pt}\ {\isadigit{2}}{\isacharparenright}{\kern0pt}\ \isaconst{sgf{\isacharunderscore}{\kern0pt}pred{\isacharunderscore}{\kern0pt}ante}\ {\isacharparenleft}{\kern0pt}\isaconst{sri{\isacharunderscore}{\kern0pt}tab{\isachardot}{\kern0pt}sgf{\isacharunderscore}{\kern0pt}gfix}\ {\isacharbraceleft}{\kern0pt}{\isadigit{1}}{\isadigit{0}}{\isacharbraceright}{\kern0pt}\ {\isacharparenleft}{\kern0pt}{\isasymlambda}{\isacharunderscore}{\kern0pt}{\isachardot}{\kern0pt}\ {\isadigit{2}}{\isacharparenright}{\kern0pt}{\isacharparenright}{\kern0pt}\ {\isacharparenleft}{\kern0pt}{\isasymlambda}{\isacharunderscore}{\kern0pt}\ {\isacharunderscore}{\kern0pt}{\isachardot}{\kern0pt}\ {\isacharbrackleft}{\kern0pt}{\isacharbrackright}{\kern0pt}{\isacharparenright}{\kern0pt}{\isacharparenright}{\kern0pt}\ \isavar{{\isasymGamma}}\ {\isacharparenleft}{\kern0pt}\isavar{x}\ \isactrlbold N{\isacharparenright}{\kern0pt}{\isasymrbrakk}\ {\isasymLongrightarrow}\ \isaconst{prf{\isacharunderscore}{\kern0pt}derives{\isachardot}{\kern0pt}entails}\ {\isacharparenleft}{\kern0pt}\isaconst{sri{\isacharunderscore}{\kern0pt}host{\isachardot}{\kern0pt}sri{\isacharunderscore}{\kern0pt}derives}\ {\isacharbraceleft}{\kern0pt}{\isadigit{1}}{\isadigit{0}}{\isacharbraceright}{\kern0pt}\ {\isacharparenleft}{\kern0pt}{\isasymlambda}{\isacharunderscore}{\kern0pt}{\isachardot}{\kern0pt}\ {\isadigit{2}}{\isacharparenright}{\kern0pt}\ \isaconst{sgf{\isacharunderscore}{\kern0pt}pred{\isacharunderscore}{\kern0pt}ante}\ {\isacharparenleft}{\kern0pt}\isaconst{sri{\isacharunderscore}{\kern0pt}tab{\isachardot}{\kern0pt}sgf{\isacharunderscore}{\kern0pt}gfix}\ {\isacharbraceleft}{\kern0pt}{\isadigit{1}}{\isadigit{0}}{\isacharbraceright}{\kern0pt}\ {\isacharparenleft}{\kern0pt}{\isasymlambda}{\isacharunderscore}{\kern0pt}{\isachardot}{\kern0pt}\ {\isadigit{2}}{\isacharparenright}{\kern0pt}{\isacharparenright}{\kern0pt}\ {\isacharparenleft}{\kern0pt}{\isasymlambda}{\isacharunderscore}{\kern0pt}\ {\isacharunderscore}{\kern0pt}{\isachardot}{\kern0pt}\ {\isacharbrackleft}{\kern0pt}{\isacharbrackright}{\kern0pt}{\isacharparenright}{\kern0pt}{\isacharparenright}{\kern0pt}\ \isavar{{\isasymGamma}}\ {\isacharparenleft}{\kern0pt}\isaconst{sgf{\isacharunderscore}{\kern0pt}Gfix}\ {\isacharparenleft}{\kern0pt}\isaconst{sgf{\isacharunderscore}{\kern0pt}ex{\isachardot}{\kern0pt}sgf{\isacharunderscore}{\kern0pt}accPhi}\ {\isadigit{1}}{\isadigit{0}}{\isacharparenright}{\kern0pt}\ \isactrlbold {\isasymcdot}\ \isavar{x}{\isacharparenright}{\kern0pt}\ {\isacharequal}{\kern0pt}\ \isaconst{prf{\isacharunderscore}{\kern0pt}derives{\isachardot}{\kern0pt}entails}\ {\isacharparenleft}{\kern0pt}\isaconst{sri{\isacharunderscore}{\kern0pt}host{\isachardot}{\kern0pt}sri{\isacharunderscore}{\kern0pt}derives}\ {\isacharbraceleft}{\kern0pt}{\isadigit{1}}{\isadigit{0}}{\isacharbraceright}{\kern0pt}\ {\isacharparenleft}{\kern0pt}{\isasymlambda}{\isacharunderscore}{\kern0pt}{\isachardot}{\kern0pt}\ {\isadigit{2}}{\isacharparenright}{\kern0pt}\ \isaconst{sgf{\isacharunderscore}{\kern0pt}pred{\isacharunderscore}{\kern0pt}ante}\ {\isacharparenleft}{\kern0pt}\isaconst{sri{\isacharunderscore}{\kern0pt}tab{\isachardot}{\kern0pt}sgf{\isacharunderscore}{\kern0pt}gfix}\ {\isacharbraceleft}{\kern0pt}{\isadigit{1}}{\isadigit{0}}{\isacharbraceright}{\kern0pt}\ {\isacharparenleft}{\kern0pt}{\isasymlambda}{\isacharunderscore}{\kern0pt}{\isachardot}{\kern0pt}\ {\isadigit{2}}{\isacharparenright}{\kern0pt}{\isacharparenright}{\kern0pt}\ {\isacharparenleft}{\kern0pt}{\isasymlambda}{\isacharunderscore}{\kern0pt}\ {\isacharunderscore}{\kern0pt}{\isachardot}{\kern0pt}\ {\isacharbrackleft}{\kern0pt}{\isacharbrackright}{\kern0pt}{\isacharparenright}{\kern0pt}{\isacharparenright}{\kern0pt}\ \isavar{{\isasymGamma}}\ {\isacharparenleft}{\kern0pt}\isaconst{trmAcc}\ \isaconst{sgr{\isacharunderscore}{\kern0pt}predR}\ \isactrlbold {\isasymcdot}\ \isavar{x}{\isacharparenright}{\kern0pt}}%
}%
\SNIP{SIGA-Paper-Statements:thm:sgr-pred-acc-all-0}{%
\isakeywordONE{thm}\isamarkupfalse%
\ sgr{\isacharunderscore}{\kern0pt}pred{\isacharunderscore}{\kern0pt}acc{\isacharunderscore}{\kern0pt}all%
\isanewline%
}%
\SNIP{SIGA-Paper-Statements:thm:sgr-pred-acc-all-1}{%
\isa{\isaconst{prf{\isacharunderscore}{\kern0pt}derives{\isachardot}{\kern0pt}entails}\ {\isacharparenleft}{\kern0pt}\isaconst{sri{\isacharunderscore}{\kern0pt}host{\isachardot}{\kern0pt}sri{\isacharunderscore}{\kern0pt}derives}\ {\isacharbraceleft}{\kern0pt}{\isadigit{1}}{\isadigit{0}}{\isacharbraceright}{\kern0pt}\ {\isacharparenleft}{\kern0pt}{\isasymlambda}{\isacharunderscore}{\kern0pt}{\isachardot}{\kern0pt}\ {\isadigit{2}}{\isacharparenright}{\kern0pt}\ \isaconst{sgf{\isacharunderscore}{\kern0pt}pred{\isacharunderscore}{\kern0pt}ante}\ {\isacharparenleft}{\kern0pt}\isaconst{sri{\isacharunderscore}{\kern0pt}tab{\isachardot}{\kern0pt}sgf{\isacharunderscore}{\kern0pt}gfix}\ {\isacharbraceleft}{\kern0pt}{\isadigit{1}}{\isadigit{0}}{\isacharbraceright}{\kern0pt}\ {\isacharparenleft}{\kern0pt}{\isasymlambda}{\isacharunderscore}{\kern0pt}{\isachardot}{\kern0pt}\ {\isadigit{2}}{\isacharparenright}{\kern0pt}{\isacharparenright}{\kern0pt}\ {\isacharparenleft}{\kern0pt}{\isasymlambda}{\isacharunderscore}{\kern0pt}\ {\isacharunderscore}{\kern0pt}{\isachardot}{\kern0pt}\ {\isacharbrackleft}{\kern0pt}{\isacharbrackright}{\kern0pt}{\isacharparenright}{\kern0pt}{\isacharparenright}{\kern0pt}\ {\isasymemptyset}\ {\isacharparenleft}{\kern0pt}\isactrlbold A\ \isactrlbold {\isasymcdot}\ {\isacharparenleft}{\kern0pt}\isactrlbold {\isasymlambda}\isaconst{trmAcc}\ \isaconst{sgr{\isacharunderscore}{\kern0pt}predR}\ \isactrlbold {\isasymcdot}\ \isactrlbold v\isactrlsub {\isadigit{0}}{\isacharparenright}{\kern0pt}{\isacharparenright}{\kern0pt}}%
}%
\SNIP{SIGA-Paper-Statements:context:rga+28-0}{%
\isakeywordONE{context}\isamarkupfalse%
\ rga%
}%
\SNIP{SIGA-Paper-Statements:thm:sgcUni-def-0}{%
\isakeywordONE{thm}\isamarkupfalse%
\ sgcUni{\isacharunderscore}{\kern0pt}def%
\isanewline%
}%
\SNIP{SIGA-Paper-Statements:thm:sgcUni-def-1}{%
\isa{\isaconst{sgcUni}\ {\isasymequiv}\ \isaconst{allq}\ {\isacharparenleft}{\kern0pt}\isaconst{allq}\ {\isacharparenleft}{\kern0pt}\isaconst{exq}\ {\isacharparenleft}{\kern0pt}\isaconst{cmp}\ \isaconst{oSeqU}\ \isactrlbold {\isasymcdot}\ \isaconst{cpPair}\ {\isacharparenleft}{\kern0pt}\isaconst{trmVar}\ {\isadigit{2}}{\isacharparenright}{\kern0pt}\ {\isacharparenleft}{\kern0pt}\isaconst{trmVar}\ {\isadigit{1}}{\isacharparenright}{\kern0pt}\ \isactrlbold {\isasymcdot}\ \isactrlbold v\isactrlsub {\isadigit{0}}\ \isactrlbold {\isacharequal}{\kern0pt}\ \isactrlbold {\isadigit{0}}{\isacharparenright}{\kern0pt}{\isacharparenright}{\kern0pt}{\isacharparenright}{\kern0pt}}%
}%
\SNIP{SIGA-Paper-Statements:thm:sgc-B87-uni-0}{%
\isakeywordONE{thm}\isamarkupfalse%
\ sgc{\isacharunderscore}{\kern0pt}B{\isadigit{8}}{\isadigit{7}}{\isacharunderscore}{\kern0pt}uni%
\isanewline%
}%
\SNIP{SIGA-Paper-Statements:thm:sgc-B87-uni-1}{%
\isa{\isaconst{prf{\isacharunderscore}{\kern0pt}derives{\isachardot}{\kern0pt}entails}\ {\isacharparenleft}{\kern0pt}\isaconst{sri{\isacharunderscore}{\kern0pt}host{\isachardot}{\kern0pt}sri{\isacharunderscore}{\kern0pt}derives}\ {\isacharbraceleft}{\kern0pt}{\isadigit{1}}{\isadigit{0}}{\isacharcomma}{\kern0pt}\ {\isadigit{1}}{\isadigit{1}}{\isacharcomma}{\kern0pt}\ {\isadigit{1}}{\isadigit{2}}{\isacharcomma}{\kern0pt}\ {\isadigit{1}}{\isadigit{3}}{\isacharbraceright}{\kern0pt}\ \isaconst{sgl{\isacharunderscore}{\kern0pt}ar{\isadigit{0}}}\ \isaconst{sgl{\isacharunderscore}{\kern0pt}ante{\isadigit{0}}}\ {\isacharparenleft}{\kern0pt}\isaconst{sri{\isacharunderscore}{\kern0pt}tab{\isachardot}{\kern0pt}sgf{\isacharunderscore}{\kern0pt}gfix}\ {\isacharbraceleft}{\kern0pt}{\isadigit{1}}{\isadigit{0}}{\isacharcomma}{\kern0pt}\ {\isadigit{1}}{\isadigit{1}}{\isacharcomma}{\kern0pt}\ {\isadigit{1}}{\isadigit{2}}{\isacharcomma}{\kern0pt}\ {\isadigit{1}}{\isadigit{3}}{\isacharbraceright}{\kern0pt}\ \isaconst{sgl{\isacharunderscore}{\kern0pt}ar{\isadigit{0}}}{\isacharparenright}{\kern0pt}\ {\isacharparenleft}{\kern0pt}{\isasymlambda}{\isacharunderscore}{\kern0pt}\ {\isacharunderscore}{\kern0pt}{\isachardot}{\kern0pt}\ {\isacharbrackleft}{\kern0pt}{\isacharbrackright}{\kern0pt}{\isacharparenright}{\kern0pt}{\isacharparenright}{\kern0pt}\ {\isasymemptyset}\ \isaconst{sgcUni}}%
}%
\SNIP{SIGA-Paper-Statements:thm:sgc-B87-uni-union-0}{%
\isakeywordONE{thm}\isamarkupfalse%
\ sgc{\isacharunderscore}{\kern0pt}B{\isadigit{8}}{\isadigit{7}}{\isacharunderscore}{\kern0pt}uni{\isacharunderscore}{\kern0pt}union%
\isanewline%
}%
\SNIP{SIGA-Paper-Statements:thm:sgc-B87-uni-union-1}{%
\isa{\isaconst{prf{\isacharunderscore}{\kern0pt}derives{\isachardot}{\kern0pt}entails}\ {\isacharparenleft}{\kern0pt}\isaconst{sri{\isacharunderscore}{\kern0pt}host{\isachardot}{\kern0pt}sri{\isacharunderscore}{\kern0pt}derives}\ \isaconst{sgw{\isacharunderscore}{\kern0pt}E}\ \isaconst{sgw{\isacharunderscore}{\kern0pt}ar}\ \isaconst{sgw{\isacharunderscore}{\kern0pt}ante}\ {\isacharparenleft}{\kern0pt}\isaconst{sri{\isacharunderscore}{\kern0pt}tab{\isachardot}{\kern0pt}sgf{\isacharunderscore}{\kern0pt}gfix}\ \isaconst{sgw{\isacharunderscore}{\kern0pt}E}\ \isaconst{sgw{\isacharunderscore}{\kern0pt}ar}{\isacharparenright}{\kern0pt}\ {\isacharparenleft}{\kern0pt}{\isasymlambda}{\isacharunderscore}{\kern0pt}\ {\isacharunderscore}{\kern0pt}{\isachardot}{\kern0pt}\ {\isacharbrackleft}{\kern0pt}{\isacharbrackright}{\kern0pt}{\isacharparenright}{\kern0pt}{\isacharparenright}{\kern0pt}\ {\isasymemptyset}\ \isaconst{sgcUni}}%
}%
\SNIP{SIGA-Paper-Statements:thm:sgcWLit-def-0}{%
\isakeywordONE{thm}\isamarkupfalse%
\ sgcWLit{\isacharunderscore}{\kern0pt}def%
\isanewline%
}%
\SNIP{SIGA-Paper-Statements:thm:sgcWLit-def-1}{%
\isa{\isaconst{sgcWLit}\ {\isasymequiv}\ \isaconst{allq}\ {\isacharparenleft}{\kern0pt}\isaconst{exq}\ {\isacharparenleft}{\kern0pt}\isaconst{cpSnd}\ {\isacharparenleft}{\kern0pt}\isaconst{cmp}\ \isaconst{seqWIdx}\ \isactrlbold {\isasymcdot}\ \isaconst{trmVar}\ {\isadigit{1}}\ \isactrlbold {\isasymcdot}\ \isactrlbold v\isactrlsub {\isadigit{0}}{\isacharparenright}{\kern0pt}\ \isactrlbold {\isacharequal}{\kern0pt}\ \isactrlbold {\isadigit{0}}{\isacharparenright}{\kern0pt}{\isacharparenright}{\kern0pt}}%
}%
\SNIP{SIGA-Paper-Statements:context:sgf-host-0}{%
\isakeywordONE{context}\isamarkupfalse%
\ sgf{\isacharunderscore}{\kern0pt}host%
}%
\SNIP{SIGA-Paper-Statements:thm:sgcw-lit-of-accT-0}{%
\isakeywordONE{thm}\isamarkupfalse%
\ sgcw{\isacharunderscore}{\kern0pt}lit{\isacharunderscore}{\kern0pt}of{\isacharunderscore}{\kern0pt}accT%
\isanewline%
}%
\SNIP{SIGA-Paper-Statements:thm:sgcw-lit-of-accT-1}{%
\isa{{\isasymemptyset}\ {\isasymturnstile}\ \isactrlbold A\ \isactrlbold {\isasymcdot}\ {\isacharparenleft}{\kern0pt}\isactrlbold {\isasymlambda}\isaconst{sri{\isacharunderscore}{\kern0pt}acc}\ {\isacharparenleft}{\kern0pt}\isaconst{pkR}\ {\isacharparenleft}{\kern0pt}\isaconst{pjLtIdx}\ \isaconst{otqVIdx}\ \isaconst{otq{\isadigit{3}}Idx}{\isacharparenright}{\kern0pt}{\isacharparenright}{\kern0pt}\ \isactrlbold {\isasymcdot}\ \isactrlbold v\isactrlsub {\isadigit{0}}{\isacharparenright}{\kern0pt}\ {\isasymLongrightarrow}\ {\isasymemptyset}\ {\isasymturnstile}\ \isaconst{sgcWLit}}%
}%
\SNIP{SIGA-Paper-Statements:context:rga+29-0}{%
\isakeywordONE{context}\isamarkupfalse%
\ rga%
}%
\SNIP{SIGA-Paper-Statements:thm:sgcw-B87W-0}{%
\isakeywordONE{thm}\isamarkupfalse%
\ sgcw{\isacharunderscore}{\kern0pt}B{\isadigit{8}}{\isadigit{7}}W%
\isanewline%
}%
\SNIP{SIGA-Paper-Statements:thm:sgcw-B87W-1}{%
\isa{\isaconst{prf{\isacharunderscore}{\kern0pt}derives{\isachardot}{\kern0pt}entails}\ {\isacharparenleft}{\kern0pt}\isaconst{sri{\isacharunderscore}{\kern0pt}host{\isachardot}{\kern0pt}sri{\isacharunderscore}{\kern0pt}derives}\ {\isacharbraceleft}{\kern0pt}{\isadigit{1}}{\isadigit{0}}{\isacharcomma}{\kern0pt}\ {\isadigit{1}}{\isadigit{1}}{\isacharcomma}{\kern0pt}\ {\isadigit{1}}{\isadigit{2}}{\isacharcomma}{\kern0pt}\ {\isadigit{1}}{\isadigit{3}}{\isacharbraceright}{\kern0pt}\ \isaconst{sgl{\isacharunderscore}{\kern0pt}ar{\isadigit{0}}}\ \isaconst{sgq{\isacharunderscore}{\kern0pt}ante{\isadigit{0}}}\ {\isacharparenleft}{\kern0pt}\isaconst{sri{\isacharunderscore}{\kern0pt}tab{\isachardot}{\kern0pt}sgf{\isacharunderscore}{\kern0pt}gfix}\ {\isacharbraceleft}{\kern0pt}{\isadigit{1}}{\isadigit{0}}{\isacharcomma}{\kern0pt}\ {\isadigit{1}}{\isadigit{1}}{\isacharcomma}{\kern0pt}\ {\isadigit{1}}{\isadigit{2}}{\isacharcomma}{\kern0pt}\ {\isadigit{1}}{\isadigit{3}}{\isacharbraceright}{\kern0pt}\ \isaconst{sgl{\isacharunderscore}{\kern0pt}ar{\isadigit{0}}}{\isacharparenright}{\kern0pt}\ {\isacharparenleft}{\kern0pt}{\isasymlambda}{\isacharunderscore}{\kern0pt}\ {\isacharunderscore}{\kern0pt}{\isachardot}{\kern0pt}\ {\isacharbrackleft}{\kern0pt}{\isacharbrackright}{\kern0pt}{\isacharparenright}{\kern0pt}{\isacharparenright}{\kern0pt}\ {\isasymemptyset}\ \isaconst{sgcWLit}}%
}%
\SNIP{SIGA-Paper-Statements:thm:bzwD-def-0}{%
\isakeywordONE{thm}\isamarkupfalse%
\ bzwD{\isacharunderscore}{\kern0pt}def%
\isanewline%
}%
\SNIP{SIGA-Paper-Statements:thm:bzwD-def-1}{%
\isa{\isaconst{bzwD}\ {\isasymequiv}\ \isaconst{prSub}\ \isaconst{cpairIdx}\ {\isacharparenleft}{\kern0pt}\isaconst{numIdx}\ {\isadigit{1}}{\isacharparenright}{\kern0pt}\ \isaconst{zeroIdx}}%
}%
\SNIP{SIGA-Paper-Statements:thm:bzwB-def-0}{%
\isakeywordONE{thm}\isamarkupfalse%
\ bzwB{\isacharunderscore}{\kern0pt}def%
\isanewline%
}%
\SNIP{SIGA-Paper-Statements:thm:bzwB-def-1}{%
\isa{\isaconst{bzwB}\ {\isasymequiv}\ \isaconst{ifIdx}\ {\isacharparenleft}{\kern0pt}\isaconst{prSub}\ \isaconst{isOTIdx}\ \isaconst{zeroIdx}\ {\isacharparenleft}{\kern0pt}\isaconst{projYIdx}\ {\isacharparenleft}{\kern0pt}\isaconst{prInit}\ \isaconst{rInitL}{\isacharparenright}{\kern0pt}{\isacharparenright}{\kern0pt}{\isacharparenright}{\kern0pt}\ {\isacharparenleft}{\kern0pt}\isaconst{ifIdx}\ {\isacharparenleft}{\kern0pt}\isaconst{prSub}\ \isaconst{oCntIdx}\ \isaconst{zeroIdx}\ {\isacharparenleft}{\kern0pt}\isaconst{projYIdx}\ {\isacharparenleft}{\kern0pt}\isaconst{prInit}\ \isaconst{rInitL}{\isacharparenright}{\kern0pt}{\isacharparenright}{\kern0pt}{\isacharparenright}{\kern0pt}\ {\isacharparenleft}{\kern0pt}\isaconst{ifIdx}\ {\isacharparenleft}{\kern0pt}\isaconst{prSub}\ \isaconst{oLvbIdx}\ {\isacharparenleft}{\kern0pt}\isaconst{projXIdx}\ {\isacharparenleft}{\kern0pt}\isaconst{prInit}\ \isaconst{rInitL}{\isacharparenright}{\kern0pt}{\isacharparenright}{\kern0pt}\ {\isacharparenleft}{\kern0pt}\isaconst{projYIdx}\ {\isacharparenleft}{\kern0pt}\isaconst{prInit}\ \isaconst{rInitL}{\isacharparenright}{\kern0pt}{\isacharparenright}{\kern0pt}{\isacharparenright}{\kern0pt}\ {\isacharparenleft}{\kern0pt}\isaconst{ifIdx}\ {\isacharparenleft}{\kern0pt}\isaconst{projXIdx}\ {\isacharparenleft}{\kern0pt}\isaconst{prInit}\ \isaconst{rInitL}{\isacharparenright}{\kern0pt}{\isacharparenright}{\kern0pt}\ {\isacharparenleft}{\kern0pt}\isaconst{prInit}\ \isaconst{rInitL}{\isacharparenright}{\kern0pt}\ \isaconst{bzwD}{\isacharparenright}{\kern0pt}\ \isaconst{bzwD}{\isacharparenright}{\kern0pt}\ \isaconst{bzwD}{\isacharparenright}{\kern0pt}\ \isaconst{bzwD}}%
}%
\SNIP{SIGA-Paper-Statements:thm:bzwS-def-0}{%
\isakeywordONE{thm}\isamarkupfalse%
\ bzwS{\isacharunderscore}{\kern0pt}def%
\isanewline%
}%
\SNIP{SIGA-Paper-Statements:thm:bzwS-def-1}{%
\isa{\isaconst{bzwS}\ \isavar{g}\ {\isasymequiv}\ \isaconst{prSub}\ \isaconst{cpairIdx}\ {\isacharparenleft}{\kern0pt}\isaconst{bzwMI}\ \isavar{g}{\isacharparenright}{\kern0pt}\ {\isacharparenleft}{\kern0pt}\isaconst{ifIdx}\ {\isacharparenleft}{\kern0pt}\isaconst{eqtIdx}\ {\isacharparenleft}{\kern0pt}\isaconst{prSub}\ \isaconst{oTipIdx}\ \isaconst{zeroIdx}\ {\isacharparenleft}{\kern0pt}\isaconst{bzwYI}\ \isavar{g}{\isacharparenright}{\kern0pt}{\isacharparenright}{\kern0pt}\ {\isacharparenleft}{\kern0pt}\isaconst{prSub}\ \isaconst{oOmIdx}\ \isaconst{zeroIdx}\ {\isacharparenleft}{\kern0pt}\isaconst{bzwMI}\ \isavar{g}{\isacharparenright}{\kern0pt}{\isacharparenright}{\kern0pt}{\isacharparenright}{\kern0pt}\ {\isacharparenleft}{\kern0pt}\isaconst{prSub}\ \isaconst{oFs{\isadigit{8}}{\isadigit{7}}Idx}\ {\isacharparenleft}{\kern0pt}\isaconst{bzwAnsI}\ \isavar{g}{\isacharparenright}{\kern0pt}\ {\isacharparenleft}{\kern0pt}\isaconst{bzwYI}\ \isavar{g}{\isacharparenright}{\kern0pt}{\isacharparenright}{\kern0pt}\ {\isacharparenleft}{\kern0pt}\isaconst{prSub}\ \isaconst{oMdIdx}\ {\isacharparenleft}{\kern0pt}\isaconst{prSub}\ \isaconst{cpairIdx}\ \isaconst{zeroIdx}\ {\isacharparenleft}{\kern0pt}\isaconst{prSub}\ \isaconst{oOmIdx}\ \isaconst{zeroIdx}\ {\isacharparenleft}{\kern0pt}\isaconst{sucIdx}\ {\isacharparenleft}{\kern0pt}\isaconst{bzwAnsI}\ \isavar{g}{\isacharparenright}{\kern0pt}{\isacharparenright}{\kern0pt}{\isacharparenright}{\kern0pt}{\isacharparenright}{\kern0pt}\ {\isacharparenleft}{\kern0pt}\isaconst{bzwYI}\ \isavar{g}{\isacharparenright}{\kern0pt}{\isacharparenright}{\kern0pt}{\isacharparenright}{\kern0pt}}%
}%
\SNIP{SIGA-Paper-Statements:thm:bzwSeqU-def-0}{%
\isakeywordONE{thm}\isamarkupfalse%
\ bzwSeqU{\isacharunderscore}{\kern0pt}def%
\isanewline%
}%
\SNIP{SIGA-Paper-Statements:thm:bzwSeqU-def-1}{%
\isa{\isaconst{bzwSeqU}\ \isavar{g}\ {\isasymequiv}\ \isaconst{prRec}\ \isaconst{bzwB}\ {\isacharparenleft}{\kern0pt}\isaconst{bzwS}\ \isavar{g}{\isacharparenright}{\kern0pt}\ \isaconst{cpairIdx}}%
}%
\SNIP{SIGA-Paper-Statements:thm:bzwUniG-def-0}{%
\isakeywordONE{thm}\isamarkupfalse%
\ bzwUniG{\isacharunderscore}{\kern0pt}def%
\isanewline%
}%
\SNIP{SIGA-Paper-Statements:thm:bzwUniG-def-1}{%
\isa{\isaconst{bzwUniG}\ \isavar{g}\ {\isasymequiv}\ \isaconst{allq}\ {\isacharparenleft}{\kern0pt}\isaconst{exq}\ {\isacharparenleft}{\kern0pt}\isaconst{cpSnd}\ {\isacharparenleft}{\kern0pt}\isaconst{cmp}\ {\isacharparenleft}{\kern0pt}\isaconst{bzwSeqU}\ \isavar{g}{\isacharparenright}{\kern0pt}\ \isactrlbold {\isasymcdot}\ \isaconst{trmVar}\ {\isadigit{1}}\ \isactrlbold {\isasymcdot}\ \isactrlbold v\isactrlsub {\isadigit{0}}{\isacharparenright}{\kern0pt}\ \isactrlbold {\isacharequal}{\kern0pt}\ \isactrlbold {\isadigit{0}}{\isacharparenright}{\kern0pt}{\isacharparenright}{\kern0pt}}%
}%
\SNIP{SIGA-Paper-Statements:thm:bzw-uniG-0}{%
\isakeywordONE{thm}\isamarkupfalse%
\ bzw{\isacharunderscore}{\kern0pt}uniG%
\isanewline%
}%
\SNIP{SIGA-Paper-Statements:thm:bzw-uniG-1}{%
\isa{\isaconst{prf{\isacharunderscore}{\kern0pt}derives{\isachardot}{\kern0pt}entails}\ {\isacharparenleft}{\kern0pt}\isaconst{sri{\isacharunderscore}{\kern0pt}host{\isachardot}{\kern0pt}sri{\isacharunderscore}{\kern0pt}derives}\ {\isacharbraceleft}{\kern0pt}{\isadigit{1}}{\isadigit{0}}{\isacharcomma}{\kern0pt}\ {\isadigit{1}}{\isadigit{1}}{\isacharcomma}{\kern0pt}\ {\isadigit{1}}{\isadigit{2}}{\isacharcomma}{\kern0pt}\ {\isadigit{1}}{\isadigit{3}}{\isacharbraceright}{\kern0pt}\ \isaconst{sgl{\isacharunderscore}{\kern0pt}ar{\isadigit{0}}}\ \isaconst{sgq{\isacharunderscore}{\kern0pt}ante{\isadigit{0}}}\ {\isacharparenleft}{\kern0pt}\isaconst{sri{\isacharunderscore}{\kern0pt}tab{\isachardot}{\kern0pt}sgf{\isacharunderscore}{\kern0pt}gfix}\ {\isacharbraceleft}{\kern0pt}{\isadigit{1}}{\isadigit{0}}{\isacharcomma}{\kern0pt}\ {\isadigit{1}}{\isadigit{1}}{\isacharcomma}{\kern0pt}\ {\isadigit{1}}{\isadigit{2}}{\isacharcomma}{\kern0pt}\ {\isadigit{1}}{\isadigit{3}}{\isacharbraceright}{\kern0pt}\ \isaconst{sgl{\isacharunderscore}{\kern0pt}ar{\isadigit{0}}}{\isacharparenright}{\kern0pt}\ {\isacharparenleft}{\kern0pt}{\isasymlambda}{\isacharunderscore}{\kern0pt}\ {\isacharunderscore}{\kern0pt}{\isachardot}{\kern0pt}\ {\isacharbrackleft}{\kern0pt}{\isacharbrackright}{\kern0pt}{\isacharparenright}{\kern0pt}{\isacharparenright}{\kern0pt}\ {\isasymemptyset}\ {\isacharparenleft}{\kern0pt}\isaconst{bzwUniG}\ \isavar{g}{\isacharparenright}{\kern0pt}}%
}%
\SNIP{SIGA-Paper-Statements:thm:bzw-uniG-sc-0}{%
\isakeywordONE{thm}\isamarkupfalse%
\ bzw{\isacharunderscore}{\kern0pt}uniG{\isacharunderscore}{\kern0pt}sc%
\isanewline%
}%
\SNIP{SIGA-Paper-Statements:thm:bzw-uniG-sc-1}{%
\isa{\isaconst{prf{\isacharunderscore}{\kern0pt}derives{\isachardot}{\kern0pt}entails}\ {\isacharparenleft}{\kern0pt}\isaconst{sri{\isacharunderscore}{\kern0pt}host{\isachardot}{\kern0pt}sri{\isacharunderscore}{\kern0pt}derives}\ \isaconst{sc{\isacharunderscore}{\kern0pt}E}\ \isaconst{sc{\isacharunderscore}{\kern0pt}ar}\ {\isacharparenleft}{\kern0pt}\isaconst{sc{\isacharunderscore}{\kern0pt}ante}\ \isaconst{sc{\isacharunderscore}{\kern0pt}AQ}\ \isaconst{sc{\isacharunderscore}{\kern0pt}RQ}{\isacharparenright}{\kern0pt}\ {\isacharparenleft}{\kern0pt}\isaconst{sri{\isacharunderscore}{\kern0pt}tab{\isachardot}{\kern0pt}sgf{\isacharunderscore}{\kern0pt}gfix}\ \isaconst{sc{\isacharunderscore}{\kern0pt}E}\ \isaconst{sc{\isacharunderscore}{\kern0pt}ar}{\isacharparenright}{\kern0pt}\ {\isacharparenleft}{\kern0pt}{\isasymlambda}{\isacharunderscore}{\kern0pt}\ {\isacharunderscore}{\kern0pt}{\isachardot}{\kern0pt}\ {\isacharbrackleft}{\kern0pt}{\isacharbrackright}{\kern0pt}{\isacharparenright}{\kern0pt}{\isacharparenright}{\kern0pt}\ {\isasymemptyset}\ {\isacharparenleft}{\kern0pt}\isaconst{bzwUniG}\ \isavar{g}{\isacharparenright}{\kern0pt}}%
}%
\SNIP{SIGA-Paper-Statements:thm:bzw-lit-of-uniG-0}{%
\isakeywordONE{thm}\isamarkupfalse%
\ bzw{\isacharunderscore}{\kern0pt}lit{\isacharunderscore}{\kern0pt}of{\isacharunderscore}{\kern0pt}uniG%
\isanewline%
}%
\SNIP{SIGA-Paper-Statements:thm:bzw-lit-of-uniG-1}{%
\isa{{\isasymlbrakk}\isaconst{wfc}\ \isavar{{\isasymGamma}}{\isacharsemicolon}{\kern0pt}\ \isavar{{\isasymGamma}}\ {\isasymturnstile}\ \isaconst{bzwUniG}\ {\isacharparenleft}{\kern0pt}\isaconst{prInit}\ \isaconst{rInitL}{\isacharparenright}{\kern0pt}{\isasymrbrakk}\ {\isasymLongrightarrow}\ \isavar{{\isasymGamma}}\ {\isasymturnstile}\ \isaconst{sgcWLit}}%
}%
\SNIP{SIGA-Paper-Statements:thm:bzwGd-def-0}{%
\isakeywordONE{thm}\isamarkupfalse%
\ bzwGd{\isacharunderscore}{\kern0pt}def%
\isanewline%
}%
\SNIP{SIGA-Paper-Statements:thm:bzwGd-def-1}{%
\isa{\isaconst{bzwGd}\ \isavar{h}\ {\isacharequal}{\kern0pt}\ {\isacharparenleft}{\kern0pt}\isaconst{cpx}\ \isavar{h}\ {\isasymnoteq}\ {\isadigit{0}}\ {\isasymand}\ \isaconst{ot{\isacharunderscore}{\kern0pt}valid}\ {\isacharparenleft}{\kern0pt}\isaconst{ot{\isacharunderscore}{\kern0pt}dec}\ {\isacharparenleft}{\kern0pt}\isaconst{cpy}\ \isavar{h}{\isacharparenright}{\kern0pt}{\isacharparenright}{\kern0pt}\ {\isasymand}\ \isaconst{ot{\isacharunderscore}{\kern0pt}cnt}\ {\isacharparenleft}{\kern0pt}\isaconst{ot{\isacharunderscore}{\kern0pt}dec}\ {\isacharparenleft}{\kern0pt}\isaconst{cpy}\ \isavar{h}{\isacharparenright}{\kern0pt}{\isacharparenright}{\kern0pt}\ {\isasymand}\ \isaconst{ot{\isacharunderscore}{\kern0pt}lvb}\ {\isacharparenleft}{\kern0pt}\isaconst{cpx}\ \isavar{h}{\isacharparenright}{\kern0pt}\ {\isacharparenleft}{\kern0pt}\isaconst{ot{\isacharunderscore}{\kern0pt}dec}\ {\isacharparenleft}{\kern0pt}\isaconst{cpy}\ \isavar{h}{\isacharparenright}{\kern0pt}{\isacharparenright}{\kern0pt}{\isacharparenright}{\kern0pt}}%
}%
\SNIP{SIGA-Paper-Statements:thm:bzwAnsU-def-0}{%
\isakeywordONE{thm}\isamarkupfalse%
\ bzwAnsU{\isacharunderscore}{\kern0pt}def%
\isanewline%
}%
\SNIP{SIGA-Paper-Statements:thm:bzwAnsU-def-1}{%
\isa{\isaconst{bzwAnsU}\ \isavar{g}\ \isavar{h}\ \isavar{i}\ {\isacharequal}{\kern0pt}\ \isaconst{pr{\isadigit{2}}fi}\ \isavar{g}\ \isavar{i}\ {\isacharparenleft}{\kern0pt}\isaconst{pr{\isadigit{2}}fi}\ {\isacharparenleft}{\kern0pt}\isaconst{bzwSeqU}\ \isavar{g}{\isacharparenright}{\kern0pt}\ \isavar{h}\ {\isacharparenleft}{\kern0pt}\isavar{i}\ {\isacharminus}{\kern0pt}\ {\isadigit{1}}{\isacharparenright}{\kern0pt}{\isacharparenright}{\kern0pt}}%
}%
\SNIP{SIGA-Paper-Statements:thm:bzwCode-def-0}{%
\isakeywordONE{thm}\isamarkupfalse%
\ bzwCode{\isacharunderscore}{\kern0pt}def%
\isanewline%
}%
\SNIP{SIGA-Paper-Statements:thm:bzwCode-def-1}{%
\isa{\isaconst{bzwCode}\ \isavar{x}\ {\isacharequal}{\kern0pt}\ {\isasymlangle}\isaconst{Suc}\ {\isacharparenleft}{\kern0pt}\isaconst{b{\isadigit{8}}{\isadigit{7}}w{\isacharunderscore}{\kern0pt}mx}\ \isavar{x}{\isacharparenright}{\kern0pt}{\isacharcomma}{\kern0pt}\isaconst{ot{\isacharunderscore}{\kern0pt}code}\ {\isacharparenleft}{\kern0pt}\isaconst{b{\isadigit{8}}{\isadigit{7}}w{\isacharunderscore}{\kern0pt}rho}\ {\isacharparenleft}{\kern0pt}\isaconst{Suc}\ {\isacharparenleft}{\kern0pt}\isaconst{b{\isadigit{8}}{\isadigit{7}}w{\isacharunderscore}{\kern0pt}mx}\ \isavar{x}{\isacharparenright}{\kern0pt}{\isacharparenright}{\kern0pt}\ \isavar{x}{\isacharparenright}{\kern0pt}{\isasymrangle}}%
}%
\SNIP{SIGA-Paper-Statements:thm:bzw-uniG-reading-dec-0}{%
\isakeywordONE{thm}\isamarkupfalse%
\ bzw{\isacharunderscore}{\kern0pt}uniG{\isacharunderscore}{\kern0pt}reading{\isacharunderscore}{\kern0pt}dec%
\isanewline%
}%
\SNIP{SIGA-Paper-Statements:thm:bzw-uniG-reading-dec-1}{%
\isa{\isaconst{bzwGd}\ \isavar{h}\ {\isasymLongrightarrow}\ {\isacharparenleft}{\kern0pt}\isaconst{cpy}\ {\isacharparenleft}{\kern0pt}\isaconst{pr{\isadigit{2}}fi}\ {\isacharparenleft}{\kern0pt}\isaconst{bzwSeqU}\ \isavar{g}{\isacharparenright}{\kern0pt}\ \isavar{h}\ \isavar{j}{\isacharparenright}{\kern0pt}\ {\isacharequal}{\kern0pt}\ {\isadigit{0}}{\isacharparenright}{\kern0pt}\ {\isacharequal}{\kern0pt}\ {\isacharparenleft}{\kern0pt}\isaconst{b{\isadigit{8}}{\isadigit{7}}w{\isacharunderscore}{\kern0pt}run}\ {\isacharparenleft}{\kern0pt}\isaconst{bzwAnsU}\ \isavar{g}\ \isavar{h}{\isacharparenright}{\kern0pt}\ {\isacharparenleft}{\kern0pt}\isaconst{b{\isadigit{8}}{\isadigit{7}}w{\isacharunderscore}{\kern0pt}unrho}\ {\isacharparenleft}{\kern0pt}\isaconst{cpx}\ \isavar{h}{\isacharparenright}{\kern0pt}\ {\isacharparenleft}{\kern0pt}\isaconst{ot{\isacharunderscore}{\kern0pt}dec}\ {\isacharparenleft}{\kern0pt}\isaconst{cpy}\ \isavar{h}{\isacharparenright}{\kern0pt}{\isacharparenright}{\kern0pt}{\isacharparenright}{\kern0pt}\ \isavar{j}\ {\isacharequal}{\kern0pt}\ \isaconst{WZ}{\isacharparenright}{\kern0pt}}%
}%
\SNIP{SIGA-Paper-Statements:thm:bzw-unguarded-0}{%
\isakeywordONE{thm}\isamarkupfalse%
\ bzw{\isacharunderscore}{\kern0pt}unguarded%
\isanewline%
}%
\SNIP{SIGA-Paper-Statements:thm:bzw-unguarded-1}{%
\isa{{\isasymnot}\ \isaconst{bzwGd}\ \isavar{h}\ {\isasymLongrightarrow}\ \isaconst{cpy}\ {\isacharparenleft}{\kern0pt}\isaconst{pr{\isadigit{2}}fi}\ {\isacharparenleft}{\kern0pt}\isaconst{bzwSeqU}\ \isavar{g}{\isacharparenright}{\kern0pt}\ \isavar{h}\ \isavar{j}{\isacharparenright}{\kern0pt}\ {\isacharequal}{\kern0pt}\ {\isadigit{0}}}%
}%
\SNIP{SIGA-Paper-Statements:thm:bzw-uniG-reading-0}{%
\isakeywordONE{thm}\isamarkupfalse%
\ bzw{\isacharunderscore}{\kern0pt}uniG{\isacharunderscore}{\kern0pt}reading%
\isanewline%
}%
\SNIP{SIGA-Paper-Statements:thm:bzw-uniG-reading-1}{%
\isa{{\isasymlbrakk}\isaconst{otw{\isacharunderscore}{\kern0pt}valid}\ \isavar{x}{\isacharsemicolon}{\kern0pt}\ \isaconst{b{\isadigit{8}}{\isadigit{7}}w{\isacharunderscore}{\kern0pt}top{\isadigit{0}}}\ \isavar{x}{\isasymrbrakk}\ {\isasymLongrightarrow}\ {\isacharparenleft}{\kern0pt}\isaconst{cpy}\ {\isacharparenleft}{\kern0pt}\isaconst{pr{\isadigit{2}}fi}\ {\isacharparenleft}{\kern0pt}\isaconst{bzwSeqU}\ \isavar{g}{\isacharparenright}{\kern0pt}\ {\isacharparenleft}{\kern0pt}\isaconst{bzwCode}\ \isavar{x}{\isacharparenright}{\kern0pt}\ \isavar{j}{\isacharparenright}{\kern0pt}\ {\isacharequal}{\kern0pt}\ {\isadigit{0}}{\isacharparenright}{\kern0pt}\ {\isacharequal}{\kern0pt}\ {\isacharparenleft}{\kern0pt}\isaconst{b{\isadigit{8}}{\isadigit{7}}w{\isacharunderscore}{\kern0pt}run}\ {\isacharparenleft}{\kern0pt}\isaconst{bzwAnsU}\ \isavar{g}\ {\isacharparenleft}{\kern0pt}\isaconst{bzwCode}\ \isavar{x}{\isacharparenright}{\kern0pt}{\isacharparenright}{\kern0pt}\ \isavar{x}\ \isavar{j}\ {\isacharequal}{\kern0pt}\ \isaconst{WZ}{\isacharparenright}{\kern0pt}}%
}%
\SNIP{SIGA-Paper-Statements:thm:bzw-uniG-reading-tree-0}{%
\isakeywordONE{thm}\isamarkupfalse%
\ bzw{\isacharunderscore}{\kern0pt}uniG{\isacharunderscore}{\kern0pt}reading{\isacharunderscore}{\kern0pt}tree%
\isanewline%
}%
\SNIP{SIGA-Paper-Statements:thm:bzw-uniG-reading-tree-1}{%
\isa{{\isasymlbrakk}\isaconst{bzw{\isacharunderscore}{\kern0pt}hydra}\ \isavar{A}{\isacharsemicolon}{\kern0pt}\ \isaconst{otw{\isacharunderscore}{\kern0pt}valid}\ {\isacharparenleft}{\kern0pt}\isaconst{bzw{\isacharunderscore}{\kern0pt}ot}\ \isavar{A}{\isacharparenright}{\kern0pt}{\isasymrbrakk}\ {\isasymLongrightarrow}\ {\isacharparenleft}{\kern0pt}\isaconst{cpy}\ {\isacharparenleft}{\kern0pt}\isaconst{pr{\isadigit{2}}fi}\ {\isacharparenleft}{\kern0pt}\isaconst{bzwSeqU}\ \isavar{g}{\isacharparenright}{\kern0pt}\ {\isacharparenleft}{\kern0pt}\isaconst{bzwCode}\ {\isacharparenleft}{\kern0pt}\isaconst{bzw{\isacharunderscore}{\kern0pt}ot}\ \isavar{A}{\isacharparenright}{\kern0pt}{\isacharparenright}{\kern0pt}\ \isavar{j}{\isacharparenright}{\kern0pt}\ {\isacharequal}{\kern0pt}\ {\isadigit{0}}{\isacharparenright}{\kern0pt}\ {\isacharequal}{\kern0pt}\ {\isacharparenleft}{\kern0pt}\isaconst{bzw{\isacharunderscore}{\kern0pt}run}\ {\isacharparenleft}{\kern0pt}\isaconst{bzwAnsU}\ \isavar{g}\ {\isacharparenleft}{\kern0pt}\isaconst{bzwCode}\ {\isacharparenleft}{\kern0pt}\isaconst{bzw{\isacharunderscore}{\kern0pt}ot}\ \isavar{A}{\isacharparenright}{\kern0pt}{\isacharparenright}{\kern0pt}{\isacharparenright}{\kern0pt}\ \isavar{A}\ \isavar{j}\ {\isacharequal}{\kern0pt}\ {\isacharbrackleft}{\kern0pt}{\isacharbrackright}{\kern0pt}{\isacharparenright}{\kern0pt}}%
}%
\SNIP{SIGA-Paper-Statements:thm:bzw-instance-0}{%
\isakeywordONE{thm}\isamarkupfalse%
\ bzw{\isacharunderscore}{\kern0pt}instance%
\isanewline%
}%
\SNIP{SIGA-Paper-Statements:thm:bzw-instance-1}{%
\isa{\isaconst{pr{\isadigit{2}}fi}\ {\isacharparenleft}{\kern0pt}\isaconst{bzwSeqU}\ {\isacharparenleft}{\kern0pt}\isaconst{prInit}\ \isaconst{rInitL}{\isacharparenright}{\kern0pt}{\isacharparenright}{\kern0pt}\ {\isacharparenleft}{\kern0pt}\isaconst{pr{\isadigit{2}}fi}\ \isaconst{seqWIdx}\ \isavar{n}\ {\isadigit{0}}{\isacharparenright}{\kern0pt}\ \isavar{j}\ {\isacharequal}{\kern0pt}\ \isaconst{pr{\isadigit{2}}fi}\ \isaconst{seqWIdx}\ \isavar{n}\ \isavar{j}}%
}%
\SNIP{SIGA-Paper-Statements:thm:b87w-valid-terminates-0}{%
\isakeywordONE{thm}\isamarkupfalse%
\ b{\isadigit{8}}{\isadigit{7}}w{\isacharunderscore}{\kern0pt}valid{\isacharunderscore}{\kern0pt}terminates%
\isanewline%
}%
\SNIP{SIGA-Paper-Statements:thm:b87w-valid-terminates-1}{%
\isa{{\isasymlbrakk}\isaconst{otw{\isacharunderscore}{\kern0pt}valid}\ \isavar{x}{\isacharsemicolon}{\kern0pt}\ \isaconst{b{\isadigit{8}}{\isadigit{7}}w{\isacharunderscore}{\kern0pt}top{\isadigit{0}}}\ \isavar{x}{\isasymrbrakk}\ {\isasymLongrightarrow}\ {\isasymexists}\isabound{j}{\isachardot}{\kern0pt}\ \isaconst{b{\isadigit{8}}{\isadigit{7}}w{\isacharunderscore}{\kern0pt}run}\ \isavar{c}\ \isavar{x}\ \isabound{j}\ {\isacharequal}{\kern0pt}\ \isaconst{WZ}}%
}%
\SNIP{SIGA-Paper-Statements:thm:bzw-valid-terminates-0}{%
\isakeywordONE{thm}\isamarkupfalse%
\ bzw{\isacharunderscore}{\kern0pt}valid{\isacharunderscore}{\kern0pt}terminates%
\isanewline%
}%
\SNIP{SIGA-Paper-Statements:thm:bzw-valid-terminates-1}{%
\isa{{\isasymlbrakk}\isaconst{bzw{\isacharunderscore}{\kern0pt}hydra}\ \isavar{A}{\isacharsemicolon}{\kern0pt}\ \isaconst{otw{\isacharunderscore}{\kern0pt}valid}\ {\isacharparenleft}{\kern0pt}\isaconst{bzw{\isacharunderscore}{\kern0pt}ot}\ \isavar{A}{\isacharparenright}{\kern0pt}{\isasymrbrakk}\ {\isasymLongrightarrow}\ {\isasymexists}\isabound{j}{\isachardot}{\kern0pt}\ \isaconst{bzw{\isacharunderscore}{\kern0pt}run}\ \isavar{c}\ \isavar{A}\ \isabound{j}\ {\isacharequal}{\kern0pt}\ {\isacharbrackleft}{\kern0pt}{\isacharbrackright}{\kern0pt}}%
}%
\SNIP{SIGA-Paper-Statements:context:rga+30-0}{%
\isakeywordONE{context}\isamarkupfalse%
\ rga%
}%
\SNIP{SIGA-Paper-Statements:thm:veb-denote-0}{%
\isakeywordONE{thm}\isamarkupfalse%
\ veb{\isacharunderscore}{\kern0pt}denote%
\isanewline%
}%
\SNIP{SIGA-Paper-Statements:thm:veb-denote-1}{%
\isa{{\isacharparenleft}{\kern0pt}{\isacharparenleft}{\kern0pt}\isaconst{veb{\isacharunderscore}{\kern0pt}code}\ \isavar{a}{\isacharcomma}{\kern0pt}\ \isaconst{veb{\isacharunderscore}{\kern0pt}code}\ \isavar{b}{\isacharparenright}{\kern0pt}\ {\isasymin}\ \isaconst{accRelO}\ \isaconst{vOp}{\isacharparenright}{\kern0pt}\ {\isacharequal}{\kern0pt}\ {\isacharparenleft}{\kern0pt}\isaconst{veb{\isacharunderscore}{\kern0pt}valid}\ \isavar{a}\ {\isasymand}\ \isaconst{veb{\isacharunderscore}{\kern0pt}valid}\ \isavar{b}\ {\isasymand}\ \isaconst{veb{\isacharunderscore}{\kern0pt}lt}\ \isavar{a}\ \isavar{b}{\isacharparenright}{\kern0pt}}%
}%
\SNIP{SIGA-Paper-Statements:thm:vpc-lt-0}{%
\isakeywordONE{thm}\isamarkupfalse%
\ vpc{\isacharunderscore}{\kern0pt}lt{\isachardot}{\kern0pt}simps%
\isanewline%
}%
\SNIP{SIGA-Paper-Statements:thm:vpc-lt-1}{%
\isa{\isaconst{vpc{\isacharunderscore}{\kern0pt}lt}\ \isaconst{PZ}\ \isaconst{PZ}\ {\isacharequal}{\kern0pt}\ \isaconst{False}\isasep\isanewline
}%
\SNIP{SIGA-Paper-Statements:thm:vpc-lt-2}{%
\isaconst{vpc{\isacharunderscore}{\kern0pt}lt}\ \isaconst{PZ}\ {\isacharparenleft}{\kern0pt}\isaconst{PPhi}\ \isavar{c}\ \isavar{d}{\isacharparenright}{\kern0pt}\ {\isacharequal}{\kern0pt}\ \isaconst{True}\isasep\isanewline
}%
\SNIP{SIGA-Paper-Statements:thm:vpc-lt-3}{%
\isaconst{vpc{\isacharunderscore}{\kern0pt}lt}\ \isaconst{PZ}\ {\isacharparenleft}{\kern0pt}\isaconst{PSum}\ {\isacharbrackleft}{\kern0pt}{\isacharbrackright}{\kern0pt}{\isacharparenright}{\kern0pt}\ {\isacharequal}{\kern0pt}\ \isaconst{False}\isasep\isanewline
}%
\SNIP{SIGA-Paper-Statements:thm:vpc-lt-4}{%
\isaconst{vpc{\isacharunderscore}{\kern0pt}lt}\ \isaconst{PZ}\ {\isacharparenleft}{\kern0pt}\isaconst{PSum}\ {\isacharparenleft}{\kern0pt}\isavar{y}\ {\isacharhash}{\kern0pt}\ \isavar{ys}{\isacharparenright}{\kern0pt}{\isacharparenright}{\kern0pt}\ {\isacharequal}{\kern0pt}\ \isaconst{True}\isasep\isanewline
}%
\SNIP{SIGA-Paper-Statements:thm:vpc-lt-5}{%
\isaconst{vpc{\isacharunderscore}{\kern0pt}lt}\ {\isacharparenleft}{\kern0pt}\isaconst{PPhi}\ \isavar{a}\ \isavar{b}{\isacharparenright}{\kern0pt}\ \isaconst{PZ}\ {\isacharequal}{\kern0pt}\ \isaconst{False}\isasep\isanewline
}%
\SNIP{SIGA-Paper-Statements:thm:vpc-lt-6}{%
\isaconst{vpc{\isacharunderscore}{\kern0pt}lt}\ {\isacharparenleft}{\kern0pt}\isaconst{PPhi}\ \isavar{a}\ \isavar{b}{\isacharparenright}{\kern0pt}\ {\isacharparenleft}{\kern0pt}\isaconst{PPhi}\ \isavar{c}\ \isavar{d}{\isacharparenright}{\kern0pt}\ {\isacharequal}{\kern0pt}\ {\isacharparenleft}{\kern0pt}\isaconst{vpc{\isacharunderscore}{\kern0pt}lt}\ \isavar{a}\ \isavar{c}\ {\isasymand}\ \isaconst{vpc{\isacharunderscore}{\kern0pt}lt}\ \isavar{b}\ {\isacharparenleft}{\kern0pt}\isaconst{PPhi}\ \isavar{c}\ \isavar{d}{\isacharparenright}{\kern0pt}\ {\isasymor}\ \isavar{a}\ {\isacharequal}{\kern0pt}\ \isavar{c}\ {\isasymand}\ \isaconst{vpc{\isacharunderscore}{\kern0pt}lt}\ \isavar{b}\ \isavar{d}\ {\isasymor}\ \isaconst{vpc{\isacharunderscore}{\kern0pt}lt}\ \isavar{c}\ \isavar{a}\ {\isasymand}\ \isaconst{vpc{\isacharunderscore}{\kern0pt}lt}\ {\isacharparenleft}{\kern0pt}\isaconst{PPhi}\ \isavar{a}\ \isavar{b}{\isacharparenright}{\kern0pt}\ \isavar{d}{\isacharparenright}{\kern0pt}\isasep\isanewline
}%
\SNIP{SIGA-Paper-Statements:thm:vpc-lt-7}{%
\isaconst{vpc{\isacharunderscore}{\kern0pt}lt}\ {\isacharparenleft}{\kern0pt}\isaconst{PPhi}\ \isavar{a}\ \isavar{b}{\isacharparenright}{\kern0pt}\ {\isacharparenleft}{\kern0pt}\isaconst{PSum}\ {\isacharbrackleft}{\kern0pt}{\isacharbrackright}{\kern0pt}{\isacharparenright}{\kern0pt}\ {\isacharequal}{\kern0pt}\ \isaconst{False}\isasep\isanewline
}%
\SNIP{SIGA-Paper-Statements:thm:vpc-lt-8}{%
\isaconst{vpc{\isacharunderscore}{\kern0pt}lt}\ {\isacharparenleft}{\kern0pt}\isaconst{PPhi}\ \isavar{a}\ \isavar{b}{\isacharparenright}{\kern0pt}\ {\isacharparenleft}{\kern0pt}\isaconst{PSum}\ {\isacharparenleft}{\kern0pt}\isavar{y}\ {\isacharhash}{\kern0pt}\ \isavar{ys}{\isacharparenright}{\kern0pt}{\isacharparenright}{\kern0pt}\ {\isacharequal}{\kern0pt}\ {\isacharparenleft}{\kern0pt}\isaconst{vpc{\isacharunderscore}{\kern0pt}lt}\ {\isacharparenleft}{\kern0pt}\isaconst{PPhi}\ \isavar{a}\ \isavar{b}{\isacharparenright}{\kern0pt}\ \isavar{y}\ {\isasymor}\ \isaconst{PPhi}\ \isavar{a}\ \isavar{b}\ {\isacharequal}{\kern0pt}\ \isavar{y}\ {\isasymand}\ \isavar{ys}\ {\isasymnoteq}\ {\isacharbrackleft}{\kern0pt}{\isacharbrackright}{\kern0pt}{\isacharparenright}{\kern0pt}\isasep\isanewline
}%
\SNIP{SIGA-Paper-Statements:thm:vpc-lt-9}{%
\isaconst{vpc{\isacharunderscore}{\kern0pt}lt}\ {\isacharparenleft}{\kern0pt}\isaconst{PSum}\ {\isacharbrackleft}{\kern0pt}{\isacharbrackright}{\kern0pt}{\isacharparenright}{\kern0pt}\ \isavar{y}\ {\isacharequal}{\kern0pt}\ \isaconst{vpc{\isacharunderscore}{\kern0pt}lt}\ \isaconst{PZ}\ \isavar{y}\isasep\isanewline
}%
\SNIP{SIGA-Paper-Statements:thm:vpc-lt-10}{%
\isaconst{vpc{\isacharunderscore}{\kern0pt}lt}\ {\isacharparenleft}{\kern0pt}\isaconst{PSum}\ {\isacharparenleft}{\kern0pt}\isavar{x}\ {\isacharhash}{\kern0pt}\ \isavar{xs}{\isacharparenright}{\kern0pt}{\isacharparenright}{\kern0pt}\ \isaconst{PZ}\ {\isacharequal}{\kern0pt}\ \isaconst{False}\isasep\isanewline
}%
\SNIP{SIGA-Paper-Statements:thm:vpc-lt-11}{%
\isaconst{vpc{\isacharunderscore}{\kern0pt}lt}\ {\isacharparenleft}{\kern0pt}\isaconst{PSum}\ {\isacharparenleft}{\kern0pt}\isavar{x}\ {\isacharhash}{\kern0pt}\ \isavar{xs}{\isacharparenright}{\kern0pt}{\isacharparenright}{\kern0pt}\ {\isacharparenleft}{\kern0pt}\isaconst{PPhi}\ \isavar{c}\ \isavar{d}{\isacharparenright}{\kern0pt}\ {\isacharequal}{\kern0pt}\ \isaconst{vpc{\isacharunderscore}{\kern0pt}lt}\ \isavar{x}\ {\isacharparenleft}{\kern0pt}\isaconst{PPhi}\ \isavar{c}\ \isavar{d}{\isacharparenright}{\kern0pt}\isasep\isanewline
}%
\SNIP{SIGA-Paper-Statements:thm:vpc-lt-12}{%
\isaconst{vpc{\isacharunderscore}{\kern0pt}lt}\ {\isacharparenleft}{\kern0pt}\isaconst{PSum}\ {\isacharparenleft}{\kern0pt}\isavar{x}\ {\isacharhash}{\kern0pt}\ \isavar{xs}{\isacharparenright}{\kern0pt}{\isacharparenright}{\kern0pt}\ {\isacharparenleft}{\kern0pt}\isaconst{PSum}\ {\isacharbrackleft}{\kern0pt}{\isacharbrackright}{\kern0pt}{\isacharparenright}{\kern0pt}\ {\isacharequal}{\kern0pt}\ \isaconst{False}\isasep\isanewline
}%
\SNIP{SIGA-Paper-Statements:thm:vpc-lt-13}{%
\isaconst{vpc{\isacharunderscore}{\kern0pt}lt}\ {\isacharparenleft}{\kern0pt}\isaconst{PSum}\ {\isacharparenleft}{\kern0pt}\isavar{x}\ {\isacharhash}{\kern0pt}\ \isavar{xs}{\isacharparenright}{\kern0pt}{\isacharparenright}{\kern0pt}\ {\isacharparenleft}{\kern0pt}\isaconst{PSum}\ {\isacharparenleft}{\kern0pt}\isavar{y}\ {\isacharhash}{\kern0pt}\ \isavar{ys}{\isacharparenright}{\kern0pt}{\isacharparenright}{\kern0pt}\ {\isacharequal}{\kern0pt}\ {\isacharparenleft}{\kern0pt}\isaconst{vpc{\isacharunderscore}{\kern0pt}lt}\ \isavar{x}\ \isavar{y}\ {\isasymor}\ \isavar{x}\ {\isacharequal}{\kern0pt}\ \isavar{y}\ {\isasymand}\ \isaconst{vpc{\isacharunderscore}{\kern0pt}lt}\ {\isacharparenleft}{\kern0pt}\isaconst{PSum}\ \isavar{xs}{\isacharparenright}{\kern0pt}\ {\isacharparenleft}{\kern0pt}\isaconst{PSum}\ \isavar{ys}{\isacharparenright}{\kern0pt}{\isacharparenright}{\kern0pt}}%
}%
\SNIP{SIGA-Paper-Statements:thm:vpc-nf-0}{%
\isakeywordONE{thm}\isamarkupfalse%
\ vpc{\isacharunderscore}{\kern0pt}nf{\isachardot}{\kern0pt}simps%
\isanewline%
}%
\SNIP{SIGA-Paper-Statements:thm:vpc-nf-1}{%
\isa{\isaconst{vpc{\isacharunderscore}{\kern0pt}nf}\ \isaconst{PZ}\ {\isacharequal}{\kern0pt}\ \isaconst{True}\isasep\isanewline
}%
\SNIP{SIGA-Paper-Statements:thm:vpc-nf-2}{%
\isaconst{vpc{\isacharunderscore}{\kern0pt}nf}\ {\isacharparenleft}{\kern0pt}\isaconst{PPhi}\ \isavar{a}\ \isavar{b}{\isacharparenright}{\kern0pt}\ {\isacharequal}{\kern0pt}\ {\isacharparenleft}{\kern0pt}\isaconst{vpc{\isacharunderscore}{\kern0pt}nf}\ \isavar{a}\ {\isasymand}\ \isaconst{vpc{\isacharunderscore}{\kern0pt}nf}\ \isavar{b}\ {\isasymand}\ \isaconst{vpc{\isacharunderscore}{\kern0pt}lt}\ \isavar{a}\ {\isacharparenleft}{\kern0pt}\isaconst{PPhi}\ \isavar{a}\ \isavar{b}{\isacharparenright}{\kern0pt}\ {\isasymand}\ \isaconst{vpc{\isacharunderscore}{\kern0pt}lt}\ \isavar{b}\ {\isacharparenleft}{\kern0pt}\isaconst{PPhi}\ \isavar{a}\ \isavar{b}{\isacharparenright}{\kern0pt}{\isacharparenright}{\kern0pt}\isasep\isanewline
}%
\SNIP{SIGA-Paper-Statements:thm:vpc-nf-3}{%
\isaconst{vpc{\isacharunderscore}{\kern0pt}nf}\ {\isacharparenleft}{\kern0pt}\isaconst{PSum}\ \isavar{xs}{\isacharparenright}{\kern0pt}\ {\isacharequal}{\kern0pt}\ {\isacharparenleft}{\kern0pt}{\isadigit{2}}\ {\isasymle}\ \isaconst{length}\ \isavar{xs}\ {\isasymand}\ {\isacharparenleft}{\kern0pt}{\isasymforall}\isabound{x}{\isasymin}\isaconst{set}\ \isavar{xs}{\isachardot}{\kern0pt}\ \isaconst{vpc{\isacharunderscore}{\kern0pt}isphi}\ \isabound{x}\ {\isasymand}\ \isaconst{vpc{\isacharunderscore}{\kern0pt}nf}\ \isabound{x}{\isacharparenright}{\kern0pt}\ {\isasymand}\ \isaconst{vpc{\isacharunderscore}{\kern0pt}desc}\ \isavar{xs}{\isacharparenright}{\kern0pt}}%
}%
\SNIP{SIGA-Paper-Statements:thm:vpc-mk-0}{%
\isakeywordONE{thm}\isamarkupfalse%
\ vpc{\isacharunderscore}{\kern0pt}mk{\isachardot}{\kern0pt}simps%
\isanewline%
}%
\SNIP{SIGA-Paper-Statements:thm:vpc-mk-1}{%
\isa{\isaconst{vpc{\isacharunderscore}{\kern0pt}mk}\ {\isacharbrackleft}{\kern0pt}{\isacharbrackright}{\kern0pt}\ {\isacharequal}{\kern0pt}\ \isaconst{PZ}\isasep\isanewline
}%
\SNIP{SIGA-Paper-Statements:thm:vpc-mk-2}{%
\isaconst{vpc{\isacharunderscore}{\kern0pt}mk}\ {\isacharbrackleft}{\kern0pt}\isavar{p}{\isacharbrackright}{\kern0pt}\ {\isacharequal}{\kern0pt}\ \isavar{p}\isasep\isanewline
}%
\SNIP{SIGA-Paper-Statements:thm:vpc-mk-3}{%
\isaconst{vpc{\isacharunderscore}{\kern0pt}mk}\ {\isacharparenleft}{\kern0pt}\isavar{p}\ {\isacharhash}{\kern0pt}\ \isavar{q}\ {\isacharhash}{\kern0pt}\ \isavar{ps}{\isacharparenright}{\kern0pt}\ {\isacharequal}{\kern0pt}\ \isaconst{PSum}\ {\isacharparenleft}{\kern0pt}\isavar{p}\ {\isacharhash}{\kern0pt}\ \isavar{q}\ {\isacharhash}{\kern0pt}\ \isavar{ps}{\isacharparenright}{\kern0pt}}%
}%
\SNIP{SIGA-Paper-Statements:thm:vpc-sum-0}{%
\isakeywordONE{thm}\isamarkupfalse%
\ vpc{\isacharunderscore}{\kern0pt}sum{\isachardot}{\kern0pt}simps%
\isanewline%
}%
\SNIP{SIGA-Paper-Statements:thm:vpc-sum-1}{%
\isa{\isaconst{vpc{\isacharunderscore}{\kern0pt}sum}\ \isaconst{VZ}\ {\isacharequal}{\kern0pt}\ {\isacharbrackleft}{\kern0pt}{\isacharbrackright}{\kern0pt}\isasep\isanewline
}%
\SNIP{SIGA-Paper-Statements:thm:vpc-sum-2}{%
\isaconst{vpc{\isacharunderscore}{\kern0pt}sum}\ {\isacharparenleft}{\kern0pt}\isaconst{VPhi}\ \isavar{a}\ \isavar{b}\ \isavar{c}{\isacharparenright}{\kern0pt}\ {\isacharequal}{\kern0pt}\ \isaconst{PPhi}\ {\isacharparenleft}{\kern0pt}\isaconst{vpc{\isacharunderscore}{\kern0pt}mk}\ {\isacharparenleft}{\kern0pt}\isaconst{vpc{\isacharunderscore}{\kern0pt}sum}\ \isavar{a}{\isacharparenright}{\kern0pt}{\isacharparenright}{\kern0pt}\ {\isacharparenleft}{\kern0pt}\isaconst{vpc{\isacharunderscore}{\kern0pt}mk}\ {\isacharparenleft}{\kern0pt}\isaconst{vpc{\isacharunderscore}{\kern0pt}sum}\ \isavar{b}{\isacharparenright}{\kern0pt}{\isacharparenright}{\kern0pt}\ {\isacharhash}{\kern0pt}\ \isaconst{vpc{\isacharunderscore}{\kern0pt}sum}\ \isavar{c}}%
}%
\SNIP{SIGA-Paper-Statements:thm:vpc-tr-def-0}{%
\isakeywordONE{thm}\isamarkupfalse%
\ vpc{\isacharunderscore}{\kern0pt}tr{\isacharunderscore}{\kern0pt}def%
\isanewline%
}%
\SNIP{SIGA-Paper-Statements:thm:vpc-tr-def-1}{%
\isa{\isaconst{vpc{\isacharunderscore}{\kern0pt}tr}\ \isavar{x}\ {\isacharequal}{\kern0pt}\ \isaconst{vpc{\isacharunderscore}{\kern0pt}mk}\ {\isacharparenleft}{\kern0pt}\isaconst{vpc{\isacharunderscore}{\kern0pt}sum}\ \isavar{x}{\isacharparenright}{\kern0pt}}%
}%
\SNIP{SIGA-Paper-Statements:thm:vpc-probe-0}{%
\isakeywordONE{thm}\isamarkupfalse%
\ vpc{\isacharunderscore}{\kern0pt}probe%
\isanewline%
}%
\SNIP{SIGA-Paper-Statements:thm:vpc-probe-1}{%
\isa{\isaconst{veb{\isacharunderscore}{\kern0pt}valid}\ {\isacharparenleft}{\kern0pt}\isaconst{VPhi}\ \isavar{a}\ \isavar{b}\ \isaconst{VZ}{\isacharparenright}{\kern0pt}\ {\isasymLongrightarrow}\ \isaconst{veb{\isacharunderscore}{\kern0pt}lt}\ \isavar{a}\ {\isacharparenleft}{\kern0pt}\isaconst{VPhi}\ \isavar{a}\ \isavar{b}\ \isaconst{VZ}{\isacharparenright}{\kern0pt}}%
}%
\SNIP{SIGA-Paper-Statements:thm:vpc-phi-cmp-0}{%
\isakeywordONE{thm}\isamarkupfalse%
\ vpc{\isacharunderscore}{\kern0pt}phi{\isacharunderscore}{\kern0pt}cmp%
\isanewline%
}%
\SNIP{SIGA-Paper-Statements:thm:vpc-phi-cmp-1}{%
\isa{{\isasymlbrakk}\isaconst{veb{\isacharunderscore}{\kern0pt}valid}\ {\isacharparenleft}{\kern0pt}\isaconst{VPhi}\ \isavar{c}\ \isavar{d}\ \isaconst{VZ}{\isacharparenright}{\kern0pt}{\isacharsemicolon}{\kern0pt}\ \isaconst{veb{\isacharunderscore}{\kern0pt}valid}\ {\isacharparenleft}{\kern0pt}\isaconst{VPhi}\ \isavar{a}\ \isavar{b}\ \isaconst{VZ}{\isacharparenright}{\kern0pt}{\isasymrbrakk}\ {\isasymLongrightarrow}\ \isaconst{veb{\isacharunderscore}{\kern0pt}lt}\ {\isacharparenleft}{\kern0pt}\isaconst{VPhi}\ \isavar{c}\ \isavar{d}\ \isaconst{VZ}{\isacharparenright}{\kern0pt}\ {\isacharparenleft}{\kern0pt}\isaconst{VPhi}\ \isavar{a}\ \isavar{b}\ \isaconst{VZ}{\isacharparenright}{\kern0pt}\ {\isacharequal}{\kern0pt}\ {\isacharparenleft}{\kern0pt}\isaconst{veb{\isacharunderscore}{\kern0pt}lt}\ \isavar{c}\ \isavar{a}\ {\isasymand}\ \isaconst{veb{\isacharunderscore}{\kern0pt}lt}\ \isavar{d}\ {\isacharparenleft}{\kern0pt}\isaconst{VPhi}\ \isavar{a}\ \isavar{b}\ \isaconst{VZ}{\isacharparenright}{\kern0pt}\ {\isasymor}\ \isavar{c}\ {\isacharequal}{\kern0pt}\ \isavar{a}\ {\isasymand}\ \isaconst{veb{\isacharunderscore}{\kern0pt}lt}\ \isavar{d}\ \isavar{b}\ {\isasymor}\ \isaconst{veb{\isacharunderscore}{\kern0pt}lt}\ \isavar{a}\ \isavar{c}\ {\isasymand}\ \isaconst{veb{\isacharunderscore}{\kern0pt}lt}\ {\isacharparenleft}{\kern0pt}\isaconst{VPhi}\ \isavar{c}\ \isavar{d}\ \isaconst{VZ}{\isacharparenright}{\kern0pt}\ \isavar{b}{\isacharparenright}{\kern0pt}}%
}%
\SNIP{SIGA-Paper-Statements:thm:vpc-lt-tr-0}{%
\isakeywordONE{thm}\isamarkupfalse%
\ vpc{\isacharunderscore}{\kern0pt}lt{\isacharunderscore}{\kern0pt}tr%
\isanewline%
}%
\SNIP{SIGA-Paper-Statements:thm:vpc-lt-tr-1}{%
\isa{{\isasymlbrakk}\isaconst{veb{\isacharunderscore}{\kern0pt}valid}\ \isavar{x}{\isacharsemicolon}{\kern0pt}\ \isaconst{veb{\isacharunderscore}{\kern0pt}valid}\ \isavar{y}{\isasymrbrakk}\ {\isasymLongrightarrow}\ \isaconst{veb{\isacharunderscore}{\kern0pt}lt}\ \isavar{x}\ \isavar{y}\ {\isacharequal}{\kern0pt}\ \isaconst{vpc{\isacharunderscore}{\kern0pt}lt}\ {\isacharparenleft}{\kern0pt}\isaconst{vpc{\isacharunderscore}{\kern0pt}tr}\ \isavar{x}{\isacharparenright}{\kern0pt}\ {\isacharparenleft}{\kern0pt}\isaconst{vpc{\isacharunderscore}{\kern0pt}tr}\ \isavar{y}{\isacharparenright}{\kern0pt}}%
}%
\SNIP{SIGA-Paper-Statements:thm:vpc-valid-iff-nf-0}{%
\isakeywordONE{thm}\isamarkupfalse%
\ vpc{\isacharunderscore}{\kern0pt}valid{\isacharunderscore}{\kern0pt}iff{\isacharunderscore}{\kern0pt}nf%
\isanewline%
}%
\SNIP{SIGA-Paper-Statements:thm:vpc-valid-iff-nf-1}{%
\isa{\isaconst{veb{\isacharunderscore}{\kern0pt}valid}\ \isavar{x}\ {\isacharequal}{\kern0pt}\ \isaconst{vpc{\isacharunderscore}{\kern0pt}nf}\ {\isacharparenleft}{\kern0pt}\isaconst{vpc{\isacharunderscore}{\kern0pt}tr}\ \isavar{x}{\isacharparenright}{\kern0pt}}%
}%
\SNIP{SIGA-Paper-Statements:thm:vpc-tr-bij-0}{%
\isakeywordONE{thm}\isamarkupfalse%
\ vpc{\isacharunderscore}{\kern0pt}tr{\isacharunderscore}{\kern0pt}bij%
\isanewline%
}%
\SNIP{SIGA-Paper-Statements:thm:vpc-tr-bij-1}{%
\isa{\isaconst{bij{\isacharunderscore}{\kern0pt}betw}\ \isaconst{vpc{\isacharunderscore}{\kern0pt}tr}\ {\isacharbraceleft}{\kern0pt}\isabound{x}{\isachardot}{\kern0pt}\ \isaconst{veb{\isacharunderscore}{\kern0pt}valid}\ \isabound{x}{\isacharbraceright}{\kern0pt}\ {\isacharbraceleft}{\kern0pt}\isabound{p}{\isachardot}{\kern0pt}\ \isaconst{vpc{\isacharunderscore}{\kern0pt}nf}\ \isabound{p}{\isacharbraceright}{\kern0pt}}%
}%
\SNIP{SIGA-Paper-Statements:context:sgo-ex+1-0}{%
\isakeywordONE{context}\isamarkupfalse%
\ sgo{\isacharunderscore}{\kern0pt}ex%
}%
\SNIP{SIGA-Paper-Statements:thm:sgc-B87-lit-otk-0}{%
\isakeywordONE{thm}\isamarkupfalse%
\ sgc{\isacharunderscore}{\kern0pt}B{\isadigit{8}}{\isadigit{7}}{\isacharunderscore}{\kern0pt}lit{\isacharunderscore}{\kern0pt}otk%
\isanewline%
}%
\SNIP{SIGA-Paper-Statements:thm:sgc-B87-lit-otk-1}{%
\isa{{\isasymemptyset}\ {\isasymturnstile}\ \isaconst{sgcLit}\ \isafree{k}}%
}%
\SNIP{SIGA-Paper-Statements:context:rga+31-0}{%
\isakeywordONE{context}\isamarkupfalse%
\ rga%
}%
\SNIP{SIGA-Paper-Statements:thm:sgc-B87-lit-univ-0}{%
\isakeywordONE{thm}\isamarkupfalse%
\ sgc{\isacharunderscore}{\kern0pt}B{\isadigit{8}}{\isadigit{7}}{\isacharunderscore}{\kern0pt}lit{\isacharunderscore}{\kern0pt}univ%
\isanewline%
}%
\SNIP{SIGA-Paper-Statements:thm:sgc-B87-lit-univ-1}{%
\isa{{\isadigit{0}}\ {\isacharless}{\kern0pt}\ \isavar{k}\ {\isasymLongrightarrow}\ \isaconst{prf{\isacharunderscore}{\kern0pt}derives{\isachardot}{\kern0pt}entails}\ {\isacharparenleft}{\kern0pt}\isaconst{sri{\isacharunderscore}{\kern0pt}host{\isachardot}{\kern0pt}sri{\isacharunderscore}{\kern0pt}derives}\ \isaconst{rku{\isacharunderscore}{\kern0pt}E}\ \isaconst{rku{\isacharunderscore}{\kern0pt}ar}\ \isaconst{rku{\isacharunderscore}{\kern0pt}ante}\ {\isacharparenleft}{\kern0pt}\isaconst{sri{\isacharunderscore}{\kern0pt}tab{\isachardot}{\kern0pt}sgf{\isacharunderscore}{\kern0pt}gfix}\ \isaconst{rku{\isacharunderscore}{\kern0pt}E}\ \isaconst{rku{\isacharunderscore}{\kern0pt}ar}{\isacharparenright}{\kern0pt}\ {\isacharparenleft}{\kern0pt}{\isasymlambda}{\isacharunderscore}{\kern0pt}\ {\isacharunderscore}{\kern0pt}{\isachardot}{\kern0pt}\ {\isacharbrackleft}{\kern0pt}{\isacharbrackright}{\kern0pt}{\isacharparenright}{\kern0pt}{\isacharparenright}{\kern0pt}\ {\isasymemptyset}\ {\isacharparenleft}{\kern0pt}\isaconst{sgcLit}\ \isavar{k}{\isacharparenright}{\kern0pt}}%
}%
\SNIP{SIGA-Paper-Statements:thm:scl-B87-uni-0}{%
\isakeywordONE{thm}\isamarkupfalse%
\ scl{\isacharunderscore}{\kern0pt}B{\isadigit{8}}{\isadigit{7}}{\isacharunderscore}{\kern0pt}uni%
\isanewline%
}%
\SNIP{SIGA-Paper-Statements:thm:scl-B87-uni-1}{%
\isa{\isaconst{prf{\isacharunderscore}{\kern0pt}derives{\isachardot}{\kern0pt}entails}\ {\isacharparenleft}{\kern0pt}\isaconst{sri{\isacharunderscore}{\kern0pt}host{\isachardot}{\kern0pt}sri{\isacharunderscore}{\kern0pt}derives}\ \isaconst{sc{\isacharunderscore}{\kern0pt}E}\ \isaconst{sc{\isacharunderscore}{\kern0pt}ar}\ {\isacharparenleft}{\kern0pt}\isaconst{sc{\isacharunderscore}{\kern0pt}ante}\ \isaconst{sc{\isacharunderscore}{\kern0pt}A{\isadigit{0}}}\ {\isacharparenleft}{\kern0pt}\isaconst{snd}\ \isaconst{sc{\isacharunderscore}{\kern0pt}P{\isadigit{0}}}{\isacharparenright}{\kern0pt}{\isacharparenright}{\kern0pt}\ {\isacharparenleft}{\kern0pt}\isaconst{sri{\isacharunderscore}{\kern0pt}tab{\isachardot}{\kern0pt}sgf{\isacharunderscore}{\kern0pt}gfix}\ \isaconst{sc{\isacharunderscore}{\kern0pt}E}\ \isaconst{sc{\isacharunderscore}{\kern0pt}ar}{\isacharparenright}{\kern0pt}\ {\isacharparenleft}{\kern0pt}{\isasymlambda}{\isacharunderscore}{\kern0pt}\ {\isacharunderscore}{\kern0pt}{\isachardot}{\kern0pt}\ {\isacharbrackleft}{\kern0pt}{\isacharbrackright}{\kern0pt}{\isacharparenright}{\kern0pt}{\isacharparenright}{\kern0pt}\ {\isasymemptyset}\ \isaconst{sgcUni}}%
}%
\SNIP{SIGA-Paper-Statements:thm:sri-tab-re-fin-0}{%
\isakeywordONE{thm}\isamarkupfalse%
\ sri{\isacharunderscore}{\kern0pt}tab{\isacharunderscore}{\kern0pt}re{\isacharunderscore}{\kern0pt}fin%
\isanewline%
}%
\SNIP{SIGA-Paper-Statements:thm:sri-tab-re-fin-1}{%
\isa{{\isasymlbrakk}\isaconst{sri{\isacharunderscore}{\kern0pt}tab}\ \isavar{slt}\ \isavar{sR}\ \isavar{E}\ \isavar{ar}\ \isavar{lv}\ \isavar{ante}{\isacharsemicolon}{\kern0pt}\ \isaconst{finite}\ \isavar{E}{\isasymrbrakk}\ {\isasymLongrightarrow}\ \isaconst{sri{\isacharunderscore}{\kern0pt}tab{\isacharunderscore}{\kern0pt}re}\ \isavar{slt}\ \isavar{sR}\ \isavar{E}\ \isavar{ar}\ \isavar{lv}\ \isavar{ante}\ {\isacharparenleft}{\kern0pt}\isaconst{sri{\isacharunderscore}{\kern0pt}arF}\ \isavar{E}\ \isavar{ar}{\isacharparenright}{\kern0pt}\ {\isacharparenleft}{\kern0pt}\isaconst{sri{\isacharunderscore}{\kern0pt}anteF}\ \isavar{E}\ \isavar{ar}\ \isavar{ante}{\isacharparenright}{\kern0pt}}%
}%
\SNIP{SIGA-Paper-Statements:context:c3x-trc-0}{%
\isakeywordONE{context}\isamarkupfalse%
\ c{\isadigit{3}}x{\isacharunderscore}{\kern0pt}trc%
}%
\SNIP{SIGA-Paper-Statements:thm:c3x-det-0}{%
\isakeywordONE{thm}\isamarkupfalse%
\ c{\isadigit{3}}x{\isacharunderscore}{\kern0pt}det%
\isanewline%
}%
\SNIP{SIGA-Paper-Statements:thm:c3x-det-1}{%
\isa{{\isasymlbrakk}\isavar{{\isasymGamma}}\ {\isasymturnstile}\ \isaconst{Tt}\ \isactrlbold {\isasymcdot}\ \isavar{j}{\isacharsemicolon}{\kern0pt}\ \isavar{{\isasymGamma}}\ {\isasymturnstile}\ \isavar{j}\ \isactrlbold N{\isacharsemicolon}{\kern0pt}\ \isaconst{wft}\ \isavar{j}{\isasymrbrakk}\ {\isasymLongrightarrow}\ \isavar{{\isasymGamma}}\ {\isasymturnstile}\ \isaconst{bsub}\ \isavar{j}\ \isaconst{c{\isadigit{3}}xDetM}}%
}%
\SNIP{SIGA-Paper-Statements:context:c3x-trcG-0}{%
\isakeywordONE{context}\isamarkupfalse%
\ c{\isadigit{3}}x{\isacharunderscore}{\kern0pt}trcG%
}%
\SNIP{SIGA-Paper-Statements:thm:c3x-excl-0}{%
\isakeywordONE{thm}\isamarkupfalse%
\ c{\isadigit{3}}x{\isacharunderscore}{\kern0pt}excl%
\isanewline%
}%
\SNIP{SIGA-Paper-Statements:thm:c3x-excl-1}{%
\isa{{\isasymlbrakk}\isavar{{\isasymGamma}}\ {\isasymturnstile}\ \isaconst{tV}\ \isaconst{Tt}\ \isavar{c}\ \isavar{v}{\isacharsemicolon}{\kern0pt}\ \isavar{{\isasymGamma}}\ {\isasymturnstile}\ \isaconst{Tt}\ \isactrlbold {\isasymcdot}\ \isaconst{trP}\ {\isacharparenleft}{\kern0pt}\isactrlbold n\isaconst{Suc}\ {\isadigit{0}}{\isacharparenright}{\kern0pt}\ \isavar{c}\ \isavar{w}{\isacharsemicolon}{\kern0pt}\ \isavar{{\isasymGamma}}\ {\isasymturnstile}\ \isavar{c}\ \isactrlbold N{\isacharsemicolon}{\kern0pt}\ \isavar{{\isasymGamma}}\ {\isasymturnstile}\ \isavar{v}\ \isactrlbold N{\isacharsemicolon}{\kern0pt}\ \isavar{{\isasymGamma}}\ {\isasymturnstile}\ \isavar{w}\ \isactrlbold N{\isacharsemicolon}{\kern0pt}\ \isaconst{wft}\ \isavar{c}{\isacharsemicolon}{\kern0pt}\ \isaconst{wft}\ \isavar{v}{\isacharsemicolon}{\kern0pt}\ \isaconst{wft}\ \isavar{w}{\isacharsemicolon}{\kern0pt}\ \isaconst{wftx}\ \isafree{E}\ \isavar{P}{\isasymrbrakk}\ {\isasymLongrightarrow}\ \isavar{{\isasymGamma}}\ {\isasymturnstile}\ \isavar{P}}%
}%
\SNIP{SIGA-Paper-Statements:thm:c3x-H-fwd-0}{%
\isakeywordONE{thm}\isamarkupfalse%
\ c{\isadigit{3}}x{\isacharunderscore}{\kern0pt}H{\isacharunderscore}{\kern0pt}fwd%
\isanewline%
}%
\SNIP{SIGA-Paper-Statements:thm:c3x-H-fwd-1}{%
\isa{{\isasymlbrakk}\isavar{{\isasymGamma}}\ {\isasymturnstile}\ \isavar{c}\ \isactrlbold N{\isacharsemicolon}{\kern0pt}\ \isavar{{\isasymGamma}}\ {\isasymturnstile}\ \isavar{c{\isacharprime}{\kern0pt}}\ \isactrlbold N{\isacharsemicolon}{\kern0pt}\ \isavar{{\isasymGamma}}\ {\isasymturnstile}\ \isavar{r}\ \isactrlbold N{\isacharsemicolon}{\kern0pt}\ \isavar{{\isasymGamma}}\ {\isasymturnstile}\ \isaconst{cpFst}\ {\isacharparenleft}{\kern0pt}\isaconst{trmPredR}\ {\isacharparenleft}{\kern0pt}\isaconst{cmp}\ {\isacharparenleft}{\kern0pt}\isaconst{headRedXWIdx}\ \isavar{Wd}{\isacharparenright}{\kern0pt}\ \isactrlbold {\isasymcdot}\ \isactrlbold {\isadigit{0}}\ \isactrlbold {\isasymcdot}\ \isaconst{cpPair}\ \isactrlbold {\isadigit{0}}\ \isavar{c}{\isacharparenright}{\kern0pt}{\isacharparenright}{\kern0pt}\ \isactrlbold {\isacharequal}{\kern0pt}\ \isactrlbold S\ \isavar{c{\isacharprime}{\kern0pt}}{\isacharsemicolon}{\kern0pt}\ \isavar{{\isasymGamma}}\ {\isasymturnstile}\ \isaconst{tV}\ \isaconst{Tt}\ \isavar{c}\ \isavar{r}{\isacharsemicolon}{\kern0pt}\ \isaconst{wft}\ \isavar{c}{\isacharsemicolon}{\kern0pt}\ \isaconst{wft}\ \isavar{c{\isacharprime}{\kern0pt}}{\isacharsemicolon}{\kern0pt}\ \isaconst{wft}\ \isavar{r}{\isasymrbrakk}\ {\isasymLongrightarrow}\ \isavar{{\isasymGamma}}\ {\isasymturnstile}\ \isaconst{tV}\ \isaconst{Tt}\ \isavar{c{\isacharprime}{\kern0pt}}\ \isavar{r}}%
}%
\SNIP{SIGA-Paper-Statements:thm:c3x-H-bwd-0}{%
\isakeywordONE{thm}\isamarkupfalse%
\ c{\isadigit{3}}x{\isacharunderscore}{\kern0pt}H{\isacharunderscore}{\kern0pt}bwd%
\isanewline%
}%
\SNIP{SIGA-Paper-Statements:thm:c3x-H-bwd-1}{%
\isa{{\isasymlbrakk}\isavar{{\isasymGamma}}\ {\isasymturnstile}\ \isavar{c}\ \isactrlbold N{\isacharsemicolon}{\kern0pt}\ \isavar{{\isasymGamma}}\ {\isasymturnstile}\ \isavar{c{\isacharprime}{\kern0pt}}\ \isactrlbold N{\isacharsemicolon}{\kern0pt}\ \isavar{{\isasymGamma}}\ {\isasymturnstile}\ \isavar{q}\ \isactrlbold N{\isacharsemicolon}{\kern0pt}\ \isavar{{\isasymGamma}}\ {\isasymturnstile}\ \isavar{r}\ \isactrlbold N{\isacharsemicolon}{\kern0pt}\ \isavar{{\isasymGamma}}\ {\isasymturnstile}\ \isaconst{iIsCode}\ \isavar{c}\ \isactrlbold {\isasymnoteq}\ \isactrlbold {\isadigit{0}}{\isacharsemicolon}{\kern0pt}\ \isavar{{\isasymGamma}}\ {\isasymturnstile}\ \isaconst{cpFst}\ {\isacharparenleft}{\kern0pt}\isaconst{trmPredR}\ {\isacharparenleft}{\kern0pt}\isaconst{cmp}\ {\isacharparenleft}{\kern0pt}\isaconst{headRedXWIdx}\ \isavar{Wd}{\isacharparenright}{\kern0pt}\ \isactrlbold {\isasymcdot}\ \isactrlbold {\isadigit{0}}\ \isactrlbold {\isasymcdot}\ \isaconst{cpPair}\ \isactrlbold {\isadigit{0}}\ \isavar{c}{\isacharparenright}{\kern0pt}{\isacharparenright}{\kern0pt}\ \isactrlbold {\isacharequal}{\kern0pt}\ \isactrlbold S\ \isavar{c{\isacharprime}{\kern0pt}}{\isacharsemicolon}{\kern0pt}\ \isavar{{\isasymGamma}}\ {\isasymturnstile}\ \isaconst{Tt}\ \isactrlbold {\isasymcdot}\ \isaconst{trP}\ \isavar{q}\ \isavar{c{\isacharprime}{\kern0pt}}\ \isavar{r}{\isacharsemicolon}{\kern0pt}\ \isaconst{wft}\ \isavar{c}{\isacharsemicolon}{\kern0pt}\ \isaconst{wft}\ \isavar{c{\isacharprime}{\kern0pt}}{\isacharsemicolon}{\kern0pt}\ \isaconst{wft}\ \isavar{q}{\isacharsemicolon}{\kern0pt}\ \isaconst{wft}\ \isavar{r}{\isasymrbrakk}\ {\isasymLongrightarrow}\ \isavar{{\isasymGamma}}\ {\isasymturnstile}\ \isaconst{Tt}\ \isactrlbold {\isasymcdot}\ \isaconst{trP}\ \isavar{q}\ \isavar{c}\ \isavar{r}}%
}%
\SNIP{SIGA-Paper-Statements:thm:c3x-claws-all-0}{%
\isakeywordONE{thm}\isamarkupfalse%
\ c{\isadigit{3}}x{\isacharunderscore}{\kern0pt}claws{\isacharunderscore}{\kern0pt}all%
\isanewline%
}%
\SNIP{SIGA-Paper-Statements:thm:c3x-claws-all-1}{%
\isa{\isaconst{c{\isadigit{3}}x{\isacharunderscore}{\kern0pt}Nw}\ \isavar{{\isasymGamma}}\ \isavar{k}\ {\isasymLongrightarrow}\ \isavar{{\isasymGamma}}\ {\isasymturnstile}\ \isaconst{tV}\ \isaconst{Tt}\ {\isacharparenleft}{\kern0pt}\isaconst{trNumC}\ \isavar{k}{\isacharparenright}{\kern0pt}\ \isavar{k}\isasep\isanewline
}%
\SNIP{SIGA-Paper-Statements:thm:c3x-claws-all-2}{%
{\isasymlbrakk}\isaconst{c{\isadigit{3}}x{\isacharunderscore}{\kern0pt}Nw}\ \isavar{{\isasymGamma}}\ \isavar{s}{\isacharsemicolon}{\kern0pt}\ \isaconst{c{\isadigit{3}}x{\isacharunderscore}{\kern0pt}Nw}\ \isavar{{\isasymGamma}}\ \isavar{v}{\isacharsemicolon}{\kern0pt}\ \isavar{{\isasymGamma}}\ {\isasymturnstile}\ \isaconst{tV}\ \isaconst{Tt}\ \isavar{s}\ \isavar{v}{\isasymrbrakk}\ {\isasymLongrightarrow}\ \isavar{{\isasymGamma}}\ {\isasymturnstile}\ \isaconst{tV}\ \isaconst{Tt}\ {\isacharparenleft}{\kern0pt}\isaconst{mkSucS}\ \isavar{s}{\isacharparenright}{\kern0pt}\ {\isacharparenleft}{\kern0pt}\isactrlbold S\ \isavar{v}{\isacharparenright}{\kern0pt}\isasep\isanewline
}%
\SNIP{SIGA-Paper-Statements:thm:c3x-claws-all-3}{%
{\isasymlbrakk}\isaconst{c{\isadigit{3}}x{\isacharunderscore}{\kern0pt}Nw}\ \isavar{{\isasymGamma}}\ \isavar{p}{\isacharsemicolon}{\kern0pt}\ \isaconst{c{\isadigit{3}}x{\isacharunderscore}{\kern0pt}Nw}\ \isavar{{\isasymGamma}}\ \isavar{q}{\isacharsemicolon}{\kern0pt}\ \isaconst{c{\isadigit{3}}x{\isacharunderscore}{\kern0pt}Nw}\ \isavar{{\isasymGamma}}\ \isavar{n}{\isacharsemicolon}{\kern0pt}\ \isavar{{\isasymGamma}}\ {\isasymturnstile}\ \isaconst{tV}\ \isaconst{Tt}\ \isavar{p}\ \isavar{n}{\isacharsemicolon}{\kern0pt}\ \isavar{{\isasymGamma}}\ {\isasymturnstile}\ \isaconst{tV}\ \isaconst{Tt}\ \isavar{q}\ \isavar{n}{\isasymrbrakk}\ {\isasymLongrightarrow}\ \isavar{{\isasymGamma}}\ {\isasymturnstile}\ \isaconst{tV}\ \isaconst{Tt}\ {\isacharparenleft}{\kern0pt}\isaconst{mkEqS}\ \isavar{p}\ \isavar{q}{\isacharparenright}{\kern0pt}\ {\isacharparenleft}{\kern0pt}\isactrlbold n\isaconst{Suc}\ {\isadigit{0}}{\isacharparenright}{\kern0pt}\isasep\isanewline
}%
\SNIP{SIGA-Paper-Statements:thm:c3x-claws-all-4}{%
{\isasymlbrakk}\isaconst{c{\isadigit{3}}x{\isacharunderscore}{\kern0pt}Nw}\ \isavar{{\isasymGamma}}\ \isavar{p}{\isacharsemicolon}{\kern0pt}\ \isaconst{c{\isadigit{3}}x{\isacharunderscore}{\kern0pt}Nw}\ \isavar{{\isasymGamma}}\ \isavar{q}{\isacharsemicolon}{\kern0pt}\ \isaconst{c{\isadigit{3}}x{\isacharunderscore}{\kern0pt}Nw}\ \isavar{{\isasymGamma}}\ \isavar{n{\isadigit{1}}{\isachardot}{\kern0pt}{\isadigit{0}}}{\isacharsemicolon}{\kern0pt}\ \isaconst{c{\isadigit{3}}x{\isacharunderscore}{\kern0pt}Nw}\ \isavar{{\isasymGamma}}\ \isavar{n{\isadigit{2}}{\isachardot}{\kern0pt}{\isadigit{0}}}{\isacharsemicolon}{\kern0pt}\ \isavar{{\isasymGamma}}\ {\isasymturnstile}\ \isactrlbold {\isasymnot}\isavar{n{\isadigit{1}}{\isachardot}{\kern0pt}{\isadigit{0}}}\ \isactrlbold {\isacharequal}{\kern0pt}\ \isavar{n{\isadigit{2}}{\isachardot}{\kern0pt}{\isadigit{0}}}{\isacharsemicolon}{\kern0pt}\ \isavar{{\isasymGamma}}\ {\isasymturnstile}\ \isaconst{tV}\ \isaconst{Tt}\ \isavar{p}\ \isavar{n{\isadigit{1}}{\isachardot}{\kern0pt}{\isadigit{0}}}{\isacharsemicolon}{\kern0pt}\ \isavar{{\isasymGamma}}\ {\isasymturnstile}\ \isaconst{tV}\ \isaconst{Tt}\ \isavar{q}\ \isavar{n{\isadigit{2}}{\isachardot}{\kern0pt}{\isadigit{0}}}{\isasymrbrakk}\ {\isasymLongrightarrow}\ \isavar{{\isasymGamma}}\ {\isasymturnstile}\ \isaconst{tV}\ \isaconst{Tt}\ {\isacharparenleft}{\kern0pt}\isaconst{mkEqS}\ \isavar{p}\ \isavar{q}{\isacharparenright}{\kern0pt}\ \isactrlbold {\isadigit{0}}\isasep\isanewline
}%
\SNIP{SIGA-Paper-Statements:thm:c3x-claws-all-5}{%
{\isasymlbrakk}\isaconst{c{\isadigit{3}}x{\isacharunderscore}{\kern0pt}Nw}\ \isavar{{\isasymGamma}}\ \isavar{p}{\isacharsemicolon}{\kern0pt}\ \isavar{{\isasymGamma}}\ {\isasymturnstile}\ \isaconst{tV}\ \isaconst{Tt}\ \isavar{p}\ \isactrlbold {\isadigit{0}}{\isasymrbrakk}\ {\isasymLongrightarrow}\ \isavar{{\isasymGamma}}\ {\isasymturnstile}\ \isaconst{tV}\ \isaconst{Tt}\ {\isacharparenleft}{\kern0pt}\isaconst{mkNegS}\ \isavar{p}{\isacharparenright}{\kern0pt}\ {\isacharparenleft}{\kern0pt}\isactrlbold n\isaconst{Suc}\ {\isadigit{0}}{\isacharparenright}{\kern0pt}\isasep\isanewline
}%
\SNIP{SIGA-Paper-Statements:thm:c3x-claws-all-6}{%
{\isasymlbrakk}\isaconst{c{\isadigit{3}}x{\isacharunderscore}{\kern0pt}Nw}\ \isavar{{\isasymGamma}}\ \isavar{p}{\isacharsemicolon}{\kern0pt}\ \isavar{{\isasymGamma}}\ {\isasymturnstile}\ \isaconst{tV}\ \isaconst{Tt}\ \isavar{p}\ {\isacharparenleft}{\kern0pt}\isactrlbold n\isaconst{Suc}\ {\isadigit{0}}{\isacharparenright}{\kern0pt}{\isasymrbrakk}\ {\isasymLongrightarrow}\ \isavar{{\isasymGamma}}\ {\isasymturnstile}\ \isaconst{tV}\ \isaconst{Tt}\ {\isacharparenleft}{\kern0pt}\isaconst{mkNegS}\ \isavar{p}{\isacharparenright}{\kern0pt}\ \isactrlbold {\isadigit{0}}\isasep\isanewline
}%
\SNIP{SIGA-Paper-Statements:thm:c3x-claws-all-7}{%
{\isasymlbrakk}\isaconst{c{\isadigit{3}}x{\isacharunderscore}{\kern0pt}Nw}\ \isavar{{\isasymGamma}}\ \isavar{p}{\isacharsemicolon}{\kern0pt}\ \isaconst{c{\isadigit{3}}x{\isacharunderscore}{\kern0pt}Nw}\ \isavar{{\isasymGamma}}\ \isavar{q}{\isacharsemicolon}{\kern0pt}\ \isavar{{\isasymGamma}}\ {\isasymturnstile}\ \isaconst{tV}\ \isaconst{Tt}\ \isavar{p}\ {\isacharparenleft}{\kern0pt}\isactrlbold n\isaconst{Suc}\ {\isadigit{0}}{\isacharparenright}{\kern0pt}{\isasymrbrakk}\ {\isasymLongrightarrow}\ \isavar{{\isasymGamma}}\ {\isasymturnstile}\ \isaconst{tV}\ \isaconst{Tt}\ {\isacharparenleft}{\kern0pt}\isaconst{mkOrS}\ \isavar{p}\ \isavar{q}{\isacharparenright}{\kern0pt}\ {\isacharparenleft}{\kern0pt}\isactrlbold n\isaconst{Suc}\ {\isadigit{0}}{\isacharparenright}{\kern0pt}\isasep\isanewline
}%
\SNIP{SIGA-Paper-Statements:thm:c3x-claws-all-8}{%
{\isasymlbrakk}\isaconst{c{\isadigit{3}}x{\isacharunderscore}{\kern0pt}Nw}\ \isavar{{\isasymGamma}}\ \isavar{p}{\isacharsemicolon}{\kern0pt}\ \isaconst{c{\isadigit{3}}x{\isacharunderscore}{\kern0pt}Nw}\ \isavar{{\isasymGamma}}\ \isavar{q}{\isacharsemicolon}{\kern0pt}\ \isavar{{\isasymGamma}}\ {\isasymturnstile}\ \isaconst{tV}\ \isaconst{Tt}\ \isavar{q}\ {\isacharparenleft}{\kern0pt}\isactrlbold n\isaconst{Suc}\ {\isadigit{0}}{\isacharparenright}{\kern0pt}{\isasymrbrakk}\ {\isasymLongrightarrow}\ \isavar{{\isasymGamma}}\ {\isasymturnstile}\ \isaconst{tV}\ \isaconst{Tt}\ {\isacharparenleft}{\kern0pt}\isaconst{mkOrS}\ \isavar{p}\ \isavar{q}{\isacharparenright}{\kern0pt}\ {\isacharparenleft}{\kern0pt}\isactrlbold n\isaconst{Suc}\ {\isadigit{0}}{\isacharparenright}{\kern0pt}\isasep\isanewline
}%
\SNIP{SIGA-Paper-Statements:thm:c3x-claws-all-9}{%
{\isasymlbrakk}\isaconst{c{\isadigit{3}}x{\isacharunderscore}{\kern0pt}Nw}\ \isavar{{\isasymGamma}}\ \isavar{p}{\isacharsemicolon}{\kern0pt}\ \isaconst{c{\isadigit{3}}x{\isacharunderscore}{\kern0pt}Nw}\ \isavar{{\isasymGamma}}\ \isavar{q}{\isacharsemicolon}{\kern0pt}\ \isavar{{\isasymGamma}}\ {\isasymturnstile}\ \isaconst{tV}\ \isaconst{Tt}\ \isavar{p}\ \isactrlbold {\isadigit{0}}{\isacharsemicolon}{\kern0pt}\ \isavar{{\isasymGamma}}\ {\isasymturnstile}\ \isaconst{tV}\ \isaconst{Tt}\ \isavar{q}\ \isactrlbold {\isadigit{0}}{\isasymrbrakk}\ {\isasymLongrightarrow}\ \isavar{{\isasymGamma}}\ {\isasymturnstile}\ \isaconst{tV}\ \isaconst{Tt}\ {\isacharparenleft}{\kern0pt}\isaconst{mkOrS}\ \isavar{p}\ \isavar{q}{\isacharparenright}{\kern0pt}\ \isactrlbold {\isadigit{0}}\isasep\isanewline
}%
\SNIP{SIGA-Paper-Statements:thm:c3x-claws-all-10}{%
{\isasymlbrakk}\isaconst{wfcW}\ {\isacharparenleft}{\kern0pt}\isaconst{wftx}\ \isafree{E}{\isacharparenright}{\kern0pt}\ \isavar{{\isasymGamma}}{\isacharsemicolon}{\kern0pt}\ \isaconst{c{\isadigit{3}}x{\isacharunderscore}{\kern0pt}Nw}\ \isavar{{\isasymGamma}}\ \isavar{p}{\isacharsemicolon}{\kern0pt}\ \isaconst{c{\isadigit{3}}x{\isacharunderscore}{\kern0pt}Nw}\ \isavar{{\isasymGamma}}\ \isavar{q}{\isacharsemicolon}{\kern0pt}\ \isavar{{\isasymGamma}}\ {\isasymturnstile}\ \isaconst{tV}\ \isaconst{Tt}\ {\isacharparenleft}{\kern0pt}\isaconst{mkOrS}\ \isavar{p}\ \isavar{q}{\isacharparenright}{\kern0pt}\ {\isacharparenleft}{\kern0pt}\isactrlbold n\isaconst{Suc}\ {\isadigit{0}}{\isacharparenright}{\kern0pt}{\isasymrbrakk}\ {\isasymLongrightarrow}\ \isavar{{\isasymGamma}}\ {\isasymturnstile}\ \isaconst{tV}\ \isaconst{Tt}\ \isavar{p}\ {\isacharparenleft}{\kern0pt}\isactrlbold n\isaconst{Suc}\ {\isadigit{0}}{\isacharparenright}{\kern0pt}\ \isactrlbold {\isasymor}\ \isaconst{tV}\ \isaconst{Tt}\ \isavar{q}\ {\isacharparenleft}{\kern0pt}\isactrlbold n\isaconst{Suc}\ {\isadigit{0}}{\isacharparenright}{\kern0pt}\isasep\isanewline
}%
\SNIP{SIGA-Paper-Statements:thm:c3x-claws-all-11}{%
{\isasymlbrakk}\isaconst{wfcW}\ {\isacharparenleft}{\kern0pt}\isaconst{wftx}\ \isafree{E}{\isacharparenright}{\kern0pt}\ \isavar{{\isasymGamma}}{\isacharsemicolon}{\kern0pt}\ \isaconst{c{\isadigit{3}}x{\isacharunderscore}{\kern0pt}Nw}\ \isavar{{\isasymGamma}}\ \isavar{p}{\isacharsemicolon}{\kern0pt}\ \isaconst{c{\isadigit{3}}x{\isacharunderscore}{\kern0pt}Nw}\ \isavar{{\isasymGamma}}\ \isavar{q}{\isacharsemicolon}{\kern0pt}\ \isavar{{\isasymGamma}}\ {\isasymturnstile}\ \isaconst{tV}\ \isaconst{Tt}\ {\isacharparenleft}{\kern0pt}\isaconst{mkOrS}\ \isavar{p}\ \isavar{q}{\isacharparenright}{\kern0pt}\ \isactrlbold {\isadigit{0}}{\isasymrbrakk}\ {\isasymLongrightarrow}\ \isavar{{\isasymGamma}}\ {\isasymturnstile}\ \isaconst{tV}\ \isaconst{Tt}\ \isavar{p}\ \isactrlbold {\isadigit{0}}\ \isactrlbold {\isasymand}\ \isaconst{tV}\ \isaconst{Tt}\ \isavar{q}\ \isactrlbold {\isadigit{0}}\isasep\isanewline
}%
\SNIP{SIGA-Paper-Statements:thm:c3x-claws-all-12}{%
{\isasymlbrakk}\isaconst{wfcW}\ {\isacharparenleft}{\kern0pt}\isaconst{wftx}\ \isafree{E}{\isacharparenright}{\kern0pt}\ \isavar{{\isasymGamma}}{\isacharsemicolon}{\kern0pt}\ \isaconst{c{\isadigit{3}}x{\isacharunderscore}{\kern0pt}Nw}\ \isavar{{\isasymGamma}}\ \isavar{cc}{\isacharsemicolon}{\kern0pt}\ \isavar{{\isasymGamma}}\ {\isasymturnstile}\ \isaconst{tV}\ \isaconst{Tt}\ {\isacharparenleft}{\kern0pt}\isaconst{mkNegS}\ \isavar{cc}{\isacharparenright}{\kern0pt}\ {\isacharparenleft}{\kern0pt}\isactrlbold n\isaconst{Suc}\ {\isadigit{0}}{\isacharparenright}{\kern0pt}{\isasymrbrakk}\ {\isasymLongrightarrow}\ \isavar{{\isasymGamma}}\ {\isasymturnstile}\ \isaconst{tV}\ \isaconst{Tt}\ \isavar{cc}\ \isactrlbold {\isadigit{0}}\isasep\isanewline
}%
\SNIP{SIGA-Paper-Statements:thm:c3x-claws-all-13}{%
{\isasymlbrakk}\isaconst{wfcW}\ {\isacharparenleft}{\kern0pt}\isaconst{wftx}\ \isafree{E}{\isacharparenright}{\kern0pt}\ \isavar{{\isasymGamma}}{\isacharsemicolon}{\kern0pt}\ \isaconst{c{\isadigit{3}}x{\isacharunderscore}{\kern0pt}Nw}\ \isavar{{\isasymGamma}}\ \isavar{cc}{\isacharsemicolon}{\kern0pt}\ \isavar{{\isasymGamma}}\ {\isasymturnstile}\ \isaconst{tV}\ \isaconst{Tt}\ {\isacharparenleft}{\kern0pt}\isaconst{mkNegS}\ \isavar{cc}{\isacharparenright}{\kern0pt}\ \isactrlbold {\isadigit{0}}{\isasymrbrakk}\ {\isasymLongrightarrow}\ \isavar{{\isasymGamma}}\ {\isasymturnstile}\ \isaconst{tV}\ \isaconst{Tt}\ \isavar{cc}\ {\isacharparenleft}{\kern0pt}\isactrlbold n\isaconst{Suc}\ {\isadigit{0}}{\isacharparenright}{\kern0pt}\isasep\isanewline
}%
\SNIP{SIGA-Paper-Statements:thm:c3x-claws-all-14}{%
{\isasymlbrakk}\isaconst{wfcW}\ {\isacharparenleft}{\kern0pt}\isaconst{wftx}\ \isafree{E}{\isacharparenright}{\kern0pt}\ \isavar{{\isasymGamma}}{\isacharsemicolon}{\kern0pt}\ \isaconst{c{\isadigit{3}}x{\isacharunderscore}{\kern0pt}Nw}\ \isavar{{\isasymGamma}}\ \isavar{a}{\isacharsemicolon}{\kern0pt}\ \isaconst{c{\isadigit{3}}x{\isacharunderscore}{\kern0pt}Nw}\ \isavar{{\isasymGamma}}\ \isavar{b}{\isacharsemicolon}{\kern0pt}\ \isavar{{\isasymGamma}}\ {\isasymturnstile}\ \isaconst{tV}\ \isaconst{Tt}\ {\isacharparenleft}{\kern0pt}\isaconst{mkEqS}\ \isavar{a}\ \isavar{b}{\isacharparenright}{\kern0pt}\ {\isacharparenleft}{\kern0pt}\isactrlbold n\isaconst{Suc}\ {\isadigit{0}}{\isacharparenright}{\kern0pt}{\isacharsemicolon}{\kern0pt}\ \isaconst{wftx}\ \isafree{E}\ \isavar{Cg}{\isacharsemicolon}{\kern0pt}\ {\isasymAnd}\isabound{{\isasymTheta}}\ \isabound{n}{\isachardot}{\kern0pt}\ {\isasymlbrakk}\isaconst{wfcW}\ {\isacharparenleft}{\kern0pt}\isaconst{wftx}\ \isafree{E}{\isacharparenright}{\kern0pt}\ \isabound{{\isasymTheta}}{\isacharsemicolon}{\kern0pt}\ {\isasymAnd}\isabound{{\isasymphi}}{\isachardot}{\kern0pt}\ \isavar{{\isasymGamma}}\ {\isasymturnstile}\ \isabound{{\isasymphi}}\ {\isasymLongrightarrow}\ \isabound{{\isasymTheta}}\ {\isasymturnstile}\ \isabound{{\isasymphi}}{\isacharsemicolon}{\kern0pt}\ \isaconst{c{\isadigit{3}}x{\isacharunderscore}{\kern0pt}Nw}\ \isabound{{\isasymTheta}}\ \isabound{n}{\isacharsemicolon}{\kern0pt}\ \isabound{{\isasymTheta}}\ {\isasymturnstile}\ \isaconst{tV}\ \isaconst{Tt}\ \isavar{a}\ \isabound{n}{\isacharsemicolon}{\kern0pt}\ \isabound{{\isasymTheta}}\ {\isasymturnstile}\ \isaconst{tV}\ \isaconst{Tt}\ \isavar{b}\ \isabound{n}{\isasymrbrakk}\ {\isasymLongrightarrow}\ \isabound{{\isasymTheta}}\ {\isasymturnstile}\ \isavar{Cg}{\isasymrbrakk}\ {\isasymLongrightarrow}\ \isavar{{\isasymGamma}}\ {\isasymturnstile}\ \isavar{Cg}\isasep\isanewline
}%
\SNIP{SIGA-Paper-Statements:thm:c3x-claws-all-15}{%
{\isasymlbrakk}\isaconst{wfcW}\ {\isacharparenleft}{\kern0pt}\isaconst{wftx}\ \isafree{E}{\isacharparenright}{\kern0pt}\ \isavar{{\isasymGamma}}{\isacharsemicolon}{\kern0pt}\ \isaconst{c{\isadigit{3}}x{\isacharunderscore}{\kern0pt}Nw}\ \isavar{{\isasymGamma}}\ \isavar{a}{\isacharsemicolon}{\kern0pt}\ \isaconst{c{\isadigit{3}}x{\isacharunderscore}{\kern0pt}Nw}\ \isavar{{\isasymGamma}}\ \isavar{b}{\isacharsemicolon}{\kern0pt}\ \isavar{{\isasymGamma}}\ {\isasymturnstile}\ \isaconst{tV}\ \isaconst{Tt}\ {\isacharparenleft}{\kern0pt}\isaconst{mkEqS}\ \isavar{a}\ \isavar{b}{\isacharparenright}{\kern0pt}\ \isactrlbold {\isadigit{0}}{\isacharsemicolon}{\kern0pt}\ \isaconst{wftx}\ \isafree{E}\ \isavar{Cg}{\isacharsemicolon}{\kern0pt}\ {\isasymAnd}\isabound{{\isasymTheta}}\ \isabound{n{\isadigit{1}}}\ \isabound{n{\isadigit{2}}}{\isachardot}{\kern0pt}\ {\isasymlbrakk}\isaconst{wfcW}\ {\isacharparenleft}{\kern0pt}\isaconst{wftx}\ \isafree{E}{\isacharparenright}{\kern0pt}\ \isabound{{\isasymTheta}}{\isacharsemicolon}{\kern0pt}\ {\isasymAnd}\isabound{{\isasymphi}}{\isachardot}{\kern0pt}\ \isavar{{\isasymGamma}}\ {\isasymturnstile}\ \isabound{{\isasymphi}}\ {\isasymLongrightarrow}\ \isabound{{\isasymTheta}}\ {\isasymturnstile}\ \isabound{{\isasymphi}}{\isacharsemicolon}{\kern0pt}\ \isaconst{c{\isadigit{3}}x{\isacharunderscore}{\kern0pt}Nw}\ \isabound{{\isasymTheta}}\ \isabound{n{\isadigit{1}}}{\isacharsemicolon}{\kern0pt}\ \isaconst{c{\isadigit{3}}x{\isacharunderscore}{\kern0pt}Nw}\ \isabound{{\isasymTheta}}\ \isabound{n{\isadigit{2}}}{\isacharsemicolon}{\kern0pt}\ \isabound{{\isasymTheta}}\ {\isasymturnstile}\ \isactrlbold {\isasymnot}\isabound{n{\isadigit{1}}}\ \isactrlbold {\isacharequal}{\kern0pt}\ \isabound{n{\isadigit{2}}}{\isacharsemicolon}{\kern0pt}\ \isabound{{\isasymTheta}}\ {\isasymturnstile}\ \isaconst{tV}\ \isaconst{Tt}\ \isavar{a}\ \isabound{n{\isadigit{1}}}{\isacharsemicolon}{\kern0pt}\ \isabound{{\isasymTheta}}\ {\isasymturnstile}\ \isaconst{tV}\ \isaconst{Tt}\ \isavar{b}\ \isabound{n{\isadigit{2}}}{\isasymrbrakk}\ {\isasymLongrightarrow}\ \isabound{{\isasymTheta}}\ {\isasymturnstile}\ \isavar{Cg}{\isasymrbrakk}\ {\isasymLongrightarrow}\ \isavar{{\isasymGamma}}\ {\isasymturnstile}\ \isavar{Cg}\isasep\isanewline
}%
\SNIP{SIGA-Paper-Statements:thm:c3x-claws-all-16}{%
{\isasymlbrakk}\isaconst{wfcW}\ {\isacharparenleft}{\kern0pt}\isaconst{wftx}\ \isafree{E}{\isacharparenright}{\kern0pt}\ \isavar{{\isasymGamma}}{\isacharsemicolon}{\kern0pt}\ \isaconst{c{\isadigit{3}}x{\isacharunderscore}{\kern0pt}Nw}\ \isavar{{\isasymGamma}}\ \isavar{r}{\isacharsemicolon}{\kern0pt}\ \isavar{{\isasymGamma}}\ {\isasymturnstile}\ \isaconst{tV}\ \isaconst{Tt}\ \isaconst{mkZeroS}\ \isavar{r}{\isasymrbrakk}\ {\isasymLongrightarrow}\ \isavar{{\isasymGamma}}\ {\isasymturnstile}\ \isavar{r}\ \isactrlbold {\isacharequal}{\kern0pt}\ \isactrlbold {\isadigit{0}}\isasep\isanewline
}%
\SNIP{SIGA-Paper-Statements:thm:c3x-claws-all-17}{%
{\isasymlbrakk}\isaconst{wfcW}\ {\isacharparenleft}{\kern0pt}\isaconst{wftx}\ \isafree{E}{\isacharparenright}{\kern0pt}\ \isavar{{\isasymGamma}}{\isacharsemicolon}{\kern0pt}\ \isaconst{c{\isadigit{3}}x{\isacharunderscore}{\kern0pt}Nw}\ \isavar{{\isasymGamma}}\ \isavar{cc}{\isacharsemicolon}{\kern0pt}\ \isaconst{c{\isadigit{3}}x{\isacharunderscore}{\kern0pt}Nw}\ \isavar{{\isasymGamma}}\ \isavar{r}{\isacharsemicolon}{\kern0pt}\ \isavar{{\isasymGamma}}\ {\isasymturnstile}\ \isaconst{tV}\ \isaconst{Tt}\ {\isacharparenleft}{\kern0pt}\isaconst{mkSucS}\ \isavar{cc}{\isacharparenright}{\kern0pt}\ \isavar{r}{\isacharsemicolon}{\kern0pt}\ \isaconst{wftx}\ \isafree{E}\ \isavar{Cg}{\isacharsemicolon}{\kern0pt}\ {\isasymAnd}\isabound{{\isasymTheta}}\ \isabound{v}{\isachardot}{\kern0pt}\ {\isasymlbrakk}\isaconst{wfcW}\ {\isacharparenleft}{\kern0pt}\isaconst{wftx}\ \isafree{E}{\isacharparenright}{\kern0pt}\ \isabound{{\isasymTheta}}{\isacharsemicolon}{\kern0pt}\ {\isasymAnd}\isabound{{\isasymphi}}{\isachardot}{\kern0pt}\ \isavar{{\isasymGamma}}\ {\isasymturnstile}\ \isabound{{\isasymphi}}\ {\isasymLongrightarrow}\ \isabound{{\isasymTheta}}\ {\isasymturnstile}\ \isabound{{\isasymphi}}{\isacharsemicolon}{\kern0pt}\ \isaconst{c{\isadigit{3}}x{\isacharunderscore}{\kern0pt}Nw}\ \isabound{{\isasymTheta}}\ \isabound{v}{\isacharsemicolon}{\kern0pt}\ \isabound{{\isasymTheta}}\ {\isasymturnstile}\ \isavar{r}\ \isactrlbold {\isacharequal}{\kern0pt}\ \isactrlbold S\ \isabound{v}{\isacharsemicolon}{\kern0pt}\ \isabound{{\isasymTheta}}\ {\isasymturnstile}\ \isaconst{tV}\ \isaconst{Tt}\ \isavar{cc}\ \isabound{v}{\isasymrbrakk}\ {\isasymLongrightarrow}\ \isabound{{\isasymTheta}}\ {\isasymturnstile}\ \isavar{Cg}{\isasymrbrakk}\ {\isasymLongrightarrow}\ \isavar{{\isasymGamma}}\ {\isasymturnstile}\ \isavar{Cg}\isasep\isanewline
}%
\SNIP{SIGA-Paper-Statements:thm:c3x-claws-all-18}{%
{\isasymlbrakk}\isavar{{\isasymGamma}}\ {\isasymturnstile}\ \isavar{c}\ \isactrlbold N{\isacharsemicolon}{\kern0pt}\ \isavar{{\isasymGamma}}\ {\isasymturnstile}\ \isavar{v}\ \isactrlbold N{\isacharsemicolon}{\kern0pt}\ \isavar{{\isasymGamma}}\ {\isasymturnstile}\ \isavar{w}\ \isactrlbold N{\isacharsemicolon}{\kern0pt}\ \isavar{{\isasymGamma}}\ {\isasymturnstile}\ \isaconst{tV}\ \isaconst{Tt}\ \isavar{c}\ \isavar{v}{\isacharsemicolon}{\kern0pt}\ \isavar{{\isasymGamma}}\ {\isasymturnstile}\ \isaconst{tV}\ \isaconst{Tt}\ \isavar{c}\ \isavar{w}{\isacharsemicolon}{\kern0pt}\ \isaconst{wft}\ \isavar{c}{\isacharsemicolon}{\kern0pt}\ \isaconst{wft}\ \isavar{v}{\isacharsemicolon}{\kern0pt}\ \isaconst{wft}\ \isavar{w}{\isasymrbrakk}\ {\isasymLongrightarrow}\ \isavar{{\isasymGamma}}\ {\isasymturnstile}\ \isavar{w}\ \isactrlbold {\isacharequal}{\kern0pt}\ \isavar{v}\isasep\isanewline
}%
\SNIP{SIGA-Paper-Statements:thm:c3x-claws-all-19}{%
{\isasymlbrakk}\isavar{{\isasymGamma}}\ {\isasymturnstile}\ \isavar{z}\ \isactrlbold N{\isacharsemicolon}{\kern0pt}\ \isavar{{\isasymGamma}}\ {\isasymturnstile}\ \isavar{k}\ \isactrlbold N{\isacharsemicolon}{\kern0pt}\ \isavar{{\isasymGamma}}\ {\isasymturnstile}\ \isavar{c}\ \isactrlbold N{\isacharsemicolon}{\kern0pt}\ \isavar{{\isasymGamma}}\ {\isasymturnstile}\ \isavar{a{\isadigit{1}}{\isachardot}{\kern0pt}{\isadigit{0}}}\ \isactrlbold N{\isacharsemicolon}{\kern0pt}\ \isavar{{\isasymGamma}}\ {\isasymturnstile}\ \isavar{a{\isadigit{2}}{\isachardot}{\kern0pt}{\isadigit{0}}}\ \isactrlbold N{\isacharsemicolon}{\kern0pt}\ \isavar{{\isasymGamma}}\ {\isasymturnstile}\ \isavar{v}\ \isactrlbold N{\isacharsemicolon}{\kern0pt}\ \isavar{{\isasymGamma}}\ {\isasymturnstile}\ \isavar{r}\ \isactrlbold N{\isacharsemicolon}{\kern0pt}\ \isavar{{\isasymGamma}}\ {\isasymturnstile}\ \isaconst{sigWfChkU}\ \isactrlbold {\isasymcdot}\ \isaconst{updSubM}\ \isavar{z}\ \isavar{k}\ \isavar{a{\isadigit{1}}{\isachardot}{\kern0pt}{\isadigit{0}}}{\isacharsemicolon}{\kern0pt}\ \isavar{{\isasymGamma}}\ {\isasymturnstile}\ \isaconst{sigWfChkU}\ \isactrlbold {\isasymcdot}\ \isaconst{updSubM}\ \isavar{z}\ \isavar{k}\ \isavar{a{\isadigit{2}}{\isachardot}{\kern0pt}{\isadigit{0}}}{\isacharsemicolon}{\kern0pt}\ \isavar{{\isasymGamma}}\ {\isasymturnstile}\ \isaconst{iWftU}\ \isavar{c}\ \isactrlbold {\isasymnoteq}\ \isactrlbold {\isadigit{0}}{\isacharsemicolon}{\kern0pt}\ \isavar{{\isasymGamma}}\ {\isasymturnstile}\ \isaconst{sigClU}\ \isavar{z}{\isacharsemicolon}{\kern0pt}\ \isavar{{\isasymGamma}}\ {\isasymturnstile}\ \isaconst{iWftU}\ \isavar{a{\isadigit{1}}{\isachardot}{\kern0pt}{\isadigit{0}}}\ \isactrlbold {\isasymnoteq}\ \isactrlbold {\isadigit{0}}{\isacharsemicolon}{\kern0pt}\ \isavar{{\isasymGamma}}\ {\isasymturnstile}\ \isaconst{iIsCode}\ \isavar{a{\isadigit{1}}{\isachardot}{\kern0pt}{\isadigit{0}}}\ \isactrlbold {\isasymnoteq}\ \isactrlbold {\isadigit{0}}{\isacharsemicolon}{\kern0pt}\ \isavar{{\isasymGamma}}\ {\isasymturnstile}\ \isaconst{iWftU}\ \isavar{a{\isadigit{2}}{\isachardot}{\kern0pt}{\isadigit{0}}}\ \isactrlbold {\isasymnoteq}\ \isactrlbold {\isadigit{0}}{\isacharsemicolon}{\kern0pt}\ \isavar{{\isasymGamma}}\ {\isasymturnstile}\ \isaconst{iIsCode}\ \isavar{a{\isadigit{2}}{\isachardot}{\kern0pt}{\isadigit{0}}}\ \isactrlbold {\isasymnoteq}\ \isactrlbold {\isadigit{0}}{\isacharsemicolon}{\kern0pt}\ \isavar{{\isasymGamma}}\ {\isasymturnstile}\ \isaconst{tV}\ \isaconst{Tt}\ \isavar{a{\isadigit{1}}{\isachardot}{\kern0pt}{\isadigit{0}}}\ \isavar{v}{\isacharsemicolon}{\kern0pt}\ \isavar{{\isasymGamma}}\ {\isasymturnstile}\ \isaconst{tV}\ \isaconst{Tt}\ \isavar{a{\isadigit{2}}{\isachardot}{\kern0pt}{\isadigit{0}}}\ \isavar{v}{\isacharsemicolon}{\kern0pt}\ \isavar{{\isasymGamma}}\ {\isasymturnstile}\ \isaconst{tV}\ \isaconst{Tt}\ {\isacharparenleft}{\kern0pt}\isaconst{iSubM}\ {\isacharparenleft}{\kern0pt}\isaconst{updSubM}\ \isavar{z}\ \isavar{k}\ \isavar{a{\isadigit{1}}{\isachardot}{\kern0pt}{\isadigit{0}}}{\isacharparenright}{\kern0pt}\ \isavar{c}{\isacharparenright}{\kern0pt}\ \isavar{r}{\isacharsemicolon}{\kern0pt}\ \isaconst{wft}\ \isavar{z}{\isacharsemicolon}{\kern0pt}\ \isaconst{wft}\ \isavar{k}{\isacharsemicolon}{\kern0pt}\ \isaconst{wft}\ \isavar{c}{\isacharsemicolon}{\kern0pt}\ \isaconst{wft}\ \isavar{a{\isadigit{1}}{\isachardot}{\kern0pt}{\isadigit{0}}}{\isacharsemicolon}{\kern0pt}\ \isaconst{wft}\ \isavar{a{\isadigit{2}}{\isachardot}{\kern0pt}{\isadigit{0}}}{\isacharsemicolon}{\kern0pt}\ \isaconst{wft}\ \isavar{v}{\isacharsemicolon}{\kern0pt}\ \isaconst{wft}\ \isavar{r}{\isasymrbrakk}\ {\isasymLongrightarrow}\ \isavar{{\isasymGamma}}\ {\isasymturnstile}\ \isaconst{tV}\ \isaconst{Tt}\ {\isacharparenleft}{\kern0pt}\isaconst{iSubM}\ {\isacharparenleft}{\kern0pt}\isaconst{updSubM}\ \isavar{z}\ \isavar{k}\ \isavar{a{\isadigit{2}}{\isachardot}{\kern0pt}{\isadigit{0}}}{\isacharparenright}{\kern0pt}\ \isavar{c}{\isacharparenright}{\kern0pt}\ \isavar{r}\isasep\isanewline
}%
\SNIP{SIGA-Paper-Statements:thm:c3x-claws-all-20}{%
{\isasymlbrakk}\isaconst{wfcW}\ {\isacharparenleft}{\kern0pt}\isaconst{wftx}\ \isafree{E}{\isacharparenright}{\kern0pt}\ \isavar{{\isasymGamma}}{\isacharsemicolon}{\kern0pt}\ \isaconst{c{\isadigit{3}}x{\isacharunderscore}{\kern0pt}Nw}\ \isavar{{\isasymGamma}}\ \isavar{r}{\isacharsemicolon}{\kern0pt}\ \isavar{{\isasymGamma}}\ {\isasymturnstile}\ \isaconst{tV}\ \isaconst{Tt}\ {\isacharparenleft}{\kern0pt}\isactrlbold n{\isasymlbrace}\isactrlbold {\isasymbottom}{\isasymrbrace}{\isacharparenright}{\kern0pt}\ \isavar{r}{\isacharsemicolon}{\kern0pt}\ \isaconst{wftx}\ \isafree{E}\ \isavar{Cg}{\isasymrbrakk}\ {\isasymLongrightarrow}\ \isavar{{\isasymGamma}}\ {\isasymturnstile}\ \isavar{Cg}\isasep\isanewline
}%
\SNIP{SIGA-Paper-Statements:thm:c3x-claws-all-21}{%
{\isasymlbrakk}\isaconst{wfcW}\ {\isacharparenleft}{\kern0pt}\isaconst{wftx}\ \isafree{E}{\isacharparenright}{\kern0pt}\ \isavar{{\isasymGamma}}{\isacharsemicolon}{\kern0pt}\ \isaconst{c{\isadigit{3}}x{\isacharunderscore}{\kern0pt}Nw}\ \isavar{{\isasymGamma}}\ \isavar{u}{\isacharsemicolon}{\kern0pt}\ \isaconst{c{\isadigit{3}}x{\isacharunderscore}{\kern0pt}Nw}\ \isavar{{\isasymGamma}}\ \isavar{j}{\isacharsemicolon}{\kern0pt}\ \isavar{{\isasymGamma}}\ {\isasymturnstile}\ \isaconst{tV}\ \isaconst{Tt}\ {\isacharparenleft}{\kern0pt}\isaconst{mkAppS}\ \isaconst{trAS}\ \isavar{u}{\isacharparenright}{\kern0pt}\ {\isacharparenleft}{\kern0pt}\isactrlbold n\isaconst{Suc}\ {\isadigit{0}}{\isacharparenright}{\kern0pt}{\isasymrbrakk}\ {\isasymLongrightarrow}\ \isavar{{\isasymGamma}}\ {\isasymturnstile}\ \isaconst{tV}\ \isaconst{Tt}\ {\isacharparenleft}{\kern0pt}\isaconst{mkAppS}\ \isavar{u}\ {\isacharparenleft}{\kern0pt}\isaconst{trNumC}\ \isavar{j}{\isacharparenright}{\kern0pt}{\isacharparenright}{\kern0pt}\ {\isacharparenleft}{\kern0pt}\isactrlbold n\isaconst{Suc}\ {\isadigit{0}}{\isacharparenright}{\kern0pt}\isasep\isanewline
}%
\SNIP{SIGA-Paper-Statements:thm:c3x-claws-all-22}{%
{\isasymlbrakk}\isaconst{c{\isadigit{3}}x{\isacharunderscore}{\kern0pt}Nw}\ \isavar{{\isasymGamma}}\ \isavar{u}{\isacharsemicolon}{\kern0pt}\ \isaconst{c{\isadigit{3}}x{\isacharunderscore}{\kern0pt}Nw}\ \isavar{{\isasymGamma}}\ \isavar{i}{\isacharsemicolon}{\kern0pt}\ \isavar{{\isasymGamma}}\ {\isasymturnstile}\ \isaconst{tV}\ \isaconst{Tt}\ {\isacharparenleft}{\kern0pt}\isaconst{mkAppS}\ \isavar{u}\ {\isacharparenleft}{\kern0pt}\isaconst{trNumC}\ \isavar{i}{\isacharparenright}{\kern0pt}{\isacharparenright}{\kern0pt}\ \isactrlbold {\isadigit{0}}{\isasymrbrakk}\ {\isasymLongrightarrow}\ \isavar{{\isasymGamma}}\ {\isasymturnstile}\ \isaconst{tV}\ \isaconst{Tt}\ {\isacharparenleft}{\kern0pt}\isaconst{mkAppS}\ \isaconst{trAS}\ \isavar{u}{\isacharparenright}{\kern0pt}\ \isactrlbold {\isadigit{0}}\isasep\isanewline
}%
\SNIP{SIGA-Paper-Statements:thm:c3x-claws-all-23}{%
\isavar{{\isasymGamma}}\ {\isasymturnstile}\ \isaconst{tHd}\ \isaconst{Tt}\ \isaconst{mkRS}\ \isaconst{hR{\isadigit{0}}C}\isasep\isanewline
}%
\SNIP{SIGA-Paper-Statements:thm:c3x-claws-all-24}{%
{\isasymlbrakk}\isaconst{c{\isadigit{3}}x{\isacharunderscore}{\kern0pt}Nw}\ \isavar{{\isasymGamma}}\ \isavar{t}{\isacharsemicolon}{\kern0pt}\ \isaconst{c{\isadigit{3}}x{\isacharunderscore}{\kern0pt}Nw}\ \isavar{{\isasymGamma}}\ \isavar{g}{\isacharsemicolon}{\kern0pt}\ \isavar{{\isasymGamma}}\ {\isasymturnstile}\ \isaconst{tHd}\ \isaconst{Tt}\ \isavar{t}\ \isaconst{hR{\isadigit{0}}C}{\isasymrbrakk}\ {\isasymLongrightarrow}\ \isavar{{\isasymGamma}}\ {\isasymturnstile}\ \isaconst{tHd}\ \isaconst{Tt}\ {\isacharparenleft}{\kern0pt}\isaconst{mkAppS}\ \isavar{t}\ \isavar{g}{\isacharparenright}{\kern0pt}\ {\isacharparenleft}{\kern0pt}\isaconst{hR{\isadigit{1}}C}\ \isavar{g}{\isacharparenright}{\kern0pt}\isasep\isanewline
}%
\SNIP{SIGA-Paper-Statements:thm:c3x-claws-all-25}{%
{\isasymlbrakk}\isaconst{c{\isadigit{3}}x{\isacharunderscore}{\kern0pt}Nw}\ \isavar{{\isasymGamma}}\ \isavar{t}{\isacharsemicolon}{\kern0pt}\ \isaconst{c{\isadigit{3}}x{\isacharunderscore}{\kern0pt}Nw}\ \isavar{{\isasymGamma}}\ \isavar{g}{\isacharsemicolon}{\kern0pt}\ \isaconst{c{\isadigit{3}}x{\isacharunderscore}{\kern0pt}Nw}\ \isavar{{\isasymGamma}}\ \isavar{h}{\isacharsemicolon}{\kern0pt}\ \isavar{{\isasymGamma}}\ {\isasymturnstile}\ \isaconst{tHd}\ \isaconst{Tt}\ \isavar{t}\ {\isacharparenleft}{\kern0pt}\isaconst{hR{\isadigit{1}}C}\ \isavar{g}{\isacharparenright}{\kern0pt}{\isasymrbrakk}\ {\isasymLongrightarrow}\ \isavar{{\isasymGamma}}\ {\isasymturnstile}\ \isaconst{tHd}\ \isaconst{Tt}\ {\isacharparenleft}{\kern0pt}\isaconst{mkAppS}\ \isavar{t}\ \isavar{h}{\isacharparenright}{\kern0pt}\ {\isacharparenleft}{\kern0pt}\isaconst{hR{\isadigit{2}}C}\ \isavar{g}\ \isavar{h}{\isacharparenright}{\kern0pt}\isasep\isanewline
}%
\SNIP{SIGA-Paper-Statements:thm:c3x-claws-all-26}{%
{\isasymlbrakk}\isaconst{c{\isadigit{3}}x{\isacharunderscore}{\kern0pt}Nw}\ \isavar{{\isasymGamma}}\ \isavar{t}{\isacharsemicolon}{\kern0pt}\ \isaconst{c{\isadigit{3}}x{\isacharunderscore}{\kern0pt}Nw}\ \isavar{{\isasymGamma}}\ \isavar{k}{\isacharsemicolon}{\kern0pt}\ \isaconst{c{\isadigit{3}}x{\isacharunderscore}{\kern0pt}Nw}\ \isavar{{\isasymGamma}}\ \isavar{g}{\isacharsemicolon}{\kern0pt}\ \isaconst{c{\isadigit{3}}x{\isacharunderscore}{\kern0pt}Nw}\ \isavar{{\isasymGamma}}\ \isavar{h}{\isacharsemicolon}{\kern0pt}\ \isaconst{c{\isadigit{3}}x{\isacharunderscore}{\kern0pt}Nw}\ \isavar{{\isasymGamma}}\ \isavar{j}{\isacharsemicolon}{\kern0pt}\ \isaconst{c{\isadigit{3}}x{\isacharunderscore}{\kern0pt}Nw}\ \isavar{{\isasymGamma}}\ \isavar{r}{\isacharsemicolon}{\kern0pt}\ \isavar{{\isasymGamma}}\ {\isasymturnstile}\ \isaconst{tHd}\ \isaconst{Tt}\ \isavar{t}\ {\isacharparenleft}{\kern0pt}\isaconst{hR{\isadigit{2}}C}\ \isavar{g}\ \isavar{h}{\isacharparenright}{\kern0pt}{\isacharsemicolon}{\kern0pt}\ \isavar{{\isasymGamma}}\ {\isasymturnstile}\ \isaconst{tV}\ \isaconst{Tt}\ \isavar{k}\ {\isacharparenleft}{\kern0pt}\isactrlbold S\ \isavar{j}{\isacharparenright}{\kern0pt}{\isacharsemicolon}{\kern0pt}\ \isavar{{\isasymGamma}}\ {\isasymturnstile}\ \isaconst{tV}\ \isaconst{Tt}\ {\isacharparenleft}{\kern0pt}\isaconst{rredC}\ \isavar{g}\ \isavar{h}\ \isavar{j}{\isacharparenright}{\kern0pt}\ \isavar{r}{\isasymrbrakk}\ {\isasymLongrightarrow}\ \isavar{{\isasymGamma}}\ {\isasymturnstile}\ \isaconst{tV}\ \isaconst{Tt}\ {\isacharparenleft}{\kern0pt}\isaconst{mkAppS}\ \isavar{t}\ \isavar{k}{\isacharparenright}{\kern0pt}\ \isavar{r}\isasep\isanewline
}%
\SNIP{SIGA-Paper-Statements:thm:c3x-claws-all-27}{%
{\isasymlbrakk}\isaconst{wfcW}\ {\isacharparenleft}{\kern0pt}\isaconst{wftx}\ \isafree{E}{\isacharparenright}{\kern0pt}\ \isavar{{\isasymGamma}}{\isacharsemicolon}{\kern0pt}\ \isaconst{c{\isadigit{3}}x{\isacharunderscore}{\kern0pt}Nw}\ \isavar{{\isasymGamma}}\ \isavar{F}{\isacharsemicolon}{\kern0pt}\ {\isasymAnd}\isabound{{\isasymTheta}}\ \isabound{n}{\isachardot}{\kern0pt}\ {\isasymlbrakk}{\isasymAnd}\isabound{{\isasymphi}}{\isachardot}{\kern0pt}\ \isavar{{\isasymGamma}}\ {\isasymturnstile}\ \isabound{{\isasymphi}}\ {\isasymLongrightarrow}\ \isabound{{\isasymTheta}}\ {\isasymturnstile}\ \isabound{{\isasymphi}}{\isacharsemicolon}{\kern0pt}\ \isaconst{wfcW}\ {\isacharparenleft}{\kern0pt}\isaconst{wftx}\ \isafree{E}{\isacharparenright}{\kern0pt}\ \isabound{{\isasymTheta}}{\isacharsemicolon}{\kern0pt}\ \isaconst{c{\isadigit{3}}x{\isacharunderscore}{\kern0pt}Nw}\ \isabound{{\isasymTheta}}\ \isabound{n}{\isasymrbrakk}\ {\isasymLongrightarrow}\ \isabound{{\isasymTheta}}\ {\isasymturnstile}\ \isaconst{tV}\ \isaconst{Tt}\ {\isacharparenleft}{\kern0pt}\isaconst{mkAppS}\ \isavar{F}\ {\isacharparenleft}{\kern0pt}\isaconst{trNumC}\ \isabound{n}{\isacharparenright}{\kern0pt}{\isacharparenright}{\kern0pt}\ {\isacharparenleft}{\kern0pt}\isactrlbold n\isaconst{Suc}\ {\isadigit{0}}{\isacharparenright}{\kern0pt}{\isasymrbrakk}\ {\isasymLongrightarrow}\ \isavar{{\isasymGamma}}\ {\isasymturnstile}\ \isaconst{tV}\ \isaconst{Tt}\ {\isacharparenleft}{\kern0pt}\isaconst{mkAppS}\ \isaconst{trAS}\ \isavar{F}{\isacharparenright}{\kern0pt}\ {\isacharparenleft}{\kern0pt}\isactrlbold n\isaconst{Suc}\ {\isadigit{0}}{\isacharparenright}{\kern0pt}\isasep\isanewline
}%
\SNIP{SIGA-Paper-Statements:thm:c3x-claws-all-28}{%
{\isasymlbrakk}\isaconst{wfcW}\ {\isacharparenleft}{\kern0pt}\isaconst{wftx}\ \isafree{E}{\isacharparenright}{\kern0pt}\ \isavar{{\isasymGamma}}{\isacharsemicolon}{\kern0pt}\ \isaconst{c{\isadigit{3}}x{\isacharunderscore}{\kern0pt}Nw}\ \isavar{{\isasymGamma}}\ \isavar{F}{\isacharsemicolon}{\kern0pt}\ \isavar{{\isasymGamma}}\ {\isasymturnstile}\ \isaconst{tV}\ \isaconst{Tt}\ {\isacharparenleft}{\kern0pt}\isaconst{mkAppS}\ \isaconst{trAS}\ \isavar{F}{\isacharparenright}{\kern0pt}\ \isactrlbold {\isadigit{0}}{\isacharsemicolon}{\kern0pt}\ \isaconst{wftx}\ \isafree{E}\ \isavar{Cg}{\isacharsemicolon}{\kern0pt}\ {\isasymAnd}\isabound{{\isasymTheta}}\ \isabound{n}{\isachardot}{\kern0pt}\ {\isasymlbrakk}{\isasymAnd}\isabound{{\isasymphi}}{\isachardot}{\kern0pt}\ \isavar{{\isasymGamma}}\ {\isasymturnstile}\ \isabound{{\isasymphi}}\ {\isasymLongrightarrow}\ \isabound{{\isasymTheta}}\ {\isasymturnstile}\ \isabound{{\isasymphi}}{\isacharsemicolon}{\kern0pt}\ \isaconst{wfcW}\ {\isacharparenleft}{\kern0pt}\isaconst{wftx}\ \isafree{E}{\isacharparenright}{\kern0pt}\ \isabound{{\isasymTheta}}{\isacharsemicolon}{\kern0pt}\ \isaconst{c{\isadigit{3}}x{\isacharunderscore}{\kern0pt}Nw}\ \isabound{{\isasymTheta}}\ \isabound{n}{\isacharsemicolon}{\kern0pt}\ \isabound{{\isasymTheta}}\ {\isasymturnstile}\ \isaconst{tV}\ \isaconst{Tt}\ {\isacharparenleft}{\kern0pt}\isaconst{mkAppS}\ \isavar{F}\ {\isacharparenleft}{\kern0pt}\isaconst{trNumC}\ \isabound{n}{\isacharparenright}{\kern0pt}{\isacharparenright}{\kern0pt}\ \isactrlbold {\isadigit{0}}{\isasymrbrakk}\ {\isasymLongrightarrow}\ \isabound{{\isasymTheta}}\ {\isasymturnstile}\ \isavar{Cg}{\isasymrbrakk}\ {\isasymLongrightarrow}\ \isavar{{\isasymGamma}}\ {\isasymturnstile}\ \isavar{Cg}}%
}%
\SNIP{SIGA-Paper-Statements:context:c3x-fk-0}{%
\isakeywordONE{context}\isamarkupfalse%
\ c{\isadigit{3}}x{\isacharunderscore}{\kern0pt}fk%
}%
\SNIP{SIGA-Paper-Statements:thm:c3x-hCon-0}{%
\isakeywordONE{thm}\isamarkupfalse%
\ c{\isadigit{3}}x{\isacharunderscore}{\kern0pt}hCon%
\isanewline%
}%
\SNIP{SIGA-Paper-Statements:thm:c3x-hCon-1}{%
\isa{{\isasymlbrakk}{\isasymemptyset}\ {\isasymturnstile}\ \isafree{Gz}\ \isactrlbold {\isasymcdot}\ \isactrlbold {\isadigit{0}}{\isacharsemicolon}{\kern0pt}\ {\isasymAnd}\isabound{D}{\isachardot}{\kern0pt}\ \isabound{D}\ {\isasymin}\ \isaconst{set}\ \isavar{L}\ {\isasymLongrightarrow}\ \isaconst{c{\isadigit{3}}xSnd}\ {\isacharparenleft}{\kern0pt}\isaconst{drvChkIdxG}\ \isavar{L}{\isacharparenright}{\kern0pt}\ \isabound{D}{\isasymrbrakk}\ {\isasymLongrightarrow}\ {\isasymemptyset}\ {\isasymturnstile}\ \isactrlbold A\ \isactrlbold {\isasymcdot}\ {\isacharparenleft}{\kern0pt}\isactrlbold {\isasymlambda}{\isacharparenleft}{\kern0pt}\isactrlbold {\isasymnot}\isaconst{iChkD}\ {\isacharparenleft}{\kern0pt}\isaconst{drvChkIdxG}\ \isavar{L}{\isacharparenright}{\kern0pt}\ \isactrlbold v\isactrlsub {\isadigit{0}}\ \isaconst{cEq{\isadigit{0}}{\isadigit{1}}}{\isacharparenright}{\kern0pt}{\isacharparenright}{\kern0pt}}%
}%
\SNIP{SIGA-Paper-Statements:context:c3x-cnvG-0}{%
\isakeywordONE{context}\isamarkupfalse%
\ c{\isadigit{3}}x{\isacharunderscore}{\kern0pt}cnvG%
}%
\SNIP{SIGA-Paper-Statements:thm:cvg-transfer-0}{%
\isakeywordONE{thm}\isamarkupfalse%
\ cvg{\isacharunderscore}{\kern0pt}transfer%
\isanewline%
}%
\SNIP{SIGA-Paper-Statements:thm:cvg-transfer-1}{%
\isa{{\isasymlbrakk}\isaconst{hi{\isachardot}{\kern0pt}c{\isadigit{3}}x{\isacharunderscore}{\kern0pt}Nw}\ \isavar{{\isasymGamma}}\ \isavar{g}{\isacharsemicolon}{\kern0pt}\ \isaconst{hi{\isachardot}{\kern0pt}c{\isadigit{3}}x{\isacharunderscore}{\kern0pt}Nw}\ \isavar{{\isasymGamma}}\ \isavar{c}{\isacharsemicolon}{\kern0pt}\ \isaconst{hi{\isachardot}{\kern0pt}c{\isadigit{3}}x{\isacharunderscore}{\kern0pt}Nw}\ \isavar{{\isasymGamma}}\ \isavar{r}{\isacharsemicolon}{\kern0pt}\ \isavar{{\isasymGamma}}\ {\isasymturnstile}\ \isaconst{hi{\isachardot}{\kern0pt}Tt}\ \isactrlbold {\isasymcdot}\ \isaconst{trP}\ \isavar{g}\ \isavar{c}\ \isavar{r}{\isacharsemicolon}{\kern0pt}\ \isavar{{\isasymGamma}}\ {\isasymturnstile}\ \isafree{G}\ \isavar{c}\ \isactrlbold {\isasymnoteq}\ \isactrlbold {\isadigit{0}}{\isasymrbrakk}\ {\isasymLongrightarrow}\ \isavar{{\isasymGamma}}\ {\isasymturnstile}\ \isaconst{lo{\isachardot}{\kern0pt}Tt}\ \isactrlbold {\isasymcdot}\ \isaconst{trP}\ \isavar{g}\ \isavar{c}\ \isavar{r}}%
}%
\SNIP{SIGA-Paper-Statements:thm:otw-bridge-k-0}{%
\isakeywordONE{thm}\isamarkupfalse%
\ otw{\isacharunderscore}{\kern0pt}bridge{\isacharunderscore}{\kern0pt}k%
\isanewline%
}%
\SNIP{SIGA-Paper-Statements:thm:otw-bridge-k-1}{%
\isa{{\isasymlbrakk}\isaconst{otw{\isacharunderscore}{\kern0pt}valid}\ \isavar{y}{\isacharsemicolon}{\kern0pt}\ \isaconst{otw{\isacharunderscore}{\kern0pt}lt}\ \isavar{y}\ {\isacharparenleft}{\kern0pt}\isaconst{WP}\ {\isacharparenleft}{\kern0pt}\isaconst{Some}\ {\isadigit{0}}{\isacharparenright}{\kern0pt}\ {\isacharparenleft}{\kern0pt}\isaconst{WP}\ {\isacharparenleft}{\kern0pt}\isaconst{Some}\ {\isacharparenleft}{\kern0pt}\isaconst{Suc}\ \isavar{k}{\isacharparenright}{\kern0pt}{\isacharparenright}{\kern0pt}\ \isaconst{WZ}\ \isaconst{WZ}{\isacharparenright}{\kern0pt}\ \isaconst{WZ}{\isacharparenright}{\kern0pt}{\isasymrbrakk}\ {\isasymLongrightarrow}\ {\isasymexists}\isabound{x}{\isachardot}{\kern0pt}\ \isavar{y}\ {\isacharequal}{\kern0pt}\ \isaconst{otw{\isacharunderscore}{\kern0pt}emb}\ \isabound{x}\ {\isasymand}\ \isaconst{ot{\isacharunderscore}{\kern0pt}valid}\ \isabound{x}\ {\isasymand}\ \isaconst{ot{\isacharunderscore}{\kern0pt}cnt}\ \isabound{x}\ {\isasymand}\ \isaconst{ot{\isacharunderscore}{\kern0pt}lvb}\ \isavar{k}\ \isabound{x}}%
}%
\SNIP{SIGA-Paper-Statements:thm:otw-bridge-omega-0}{%
\isakeywordONE{thm}\isamarkupfalse%
\ otw{\isacharunderscore}{\kern0pt}bridge{\isacharunderscore}{\kern0pt}omega%
\isanewline%
}%
\SNIP{SIGA-Paper-Statements:thm:otw-bridge-omega-1}{%
\isa{{\isasymlbrakk}\isaconst{otw{\isacharunderscore}{\kern0pt}valid}\ \isavar{y}{\isacharsemicolon}{\kern0pt}\ \isaconst{otw{\isacharunderscore}{\kern0pt}lt}\ \isavar{y}\ {\isacharparenleft}{\kern0pt}\isaconst{WP}\ {\isacharparenleft}{\kern0pt}\isaconst{Some}\ {\isadigit{0}}{\isacharparenright}{\kern0pt}\ {\isacharparenleft}{\kern0pt}\isaconst{WP}\ \isaconst{None}\ \isaconst{WZ}\ \isaconst{WZ}{\isacharparenright}{\kern0pt}\ \isaconst{WZ}{\isacharparenright}{\kern0pt}{\isasymrbrakk}\ {\isasymLongrightarrow}\ {\isasymexists}\isabound{x}{\isachardot}{\kern0pt}\ \isavar{y}\ {\isacharequal}{\kern0pt}\ \isaconst{otw{\isacharunderscore}{\kern0pt}emb}\ \isabound{x}\ {\isasymand}\ \isaconst{ot{\isacharunderscore}{\kern0pt}valid}\ \isabound{x}\ {\isasymand}\ \isaconst{ot{\isacharunderscore}{\kern0pt}cnt}\ \isabound{x}}%
}%
\SNIP{SIGA-Paper-Statements:context:sgf-host+1-0}{%
\isakeywordONE{context}\isamarkupfalse%
\ sgf{\isacharunderscore}{\kern0pt}host%
}%
\SNIP{SIGA-Paper-Statements:thm:sgc-GTI-of-WF-0}{%
\isakeywordONE{thm}\isamarkupfalse%
\ sgc{\isacharunderscore}{\kern0pt}GTI{\isacharunderscore}{\kern0pt}of{\isacharunderscore}{\kern0pt}WF%
\isanewline%
}%
\SNIP{SIGA-Paper-Statements:thm:sgc-GTI-of-WF-1}{%
\isa{{\isasymlbrakk}\isaconst{Syntax{\isacharunderscore}{\kern0pt}Term{\isachardot}{\kern0pt}closed}\ \isavar{F}{\isacharsemicolon}{\kern0pt}\ \isaconst{Syntax{\isacharunderscore}{\kern0pt}Term{\isachardot}{\kern0pt}closed}\ \isavar{od}{\isacharsemicolon}{\kern0pt}\ \isaconst{Syntax{\isacharunderscore}{\kern0pt}Term{\isachardot}{\kern0pt}closed}\ \isavar{lt}{\isacharsemicolon}{\kern0pt}\ \isaconst{Syntax{\isacharunderscore}{\kern0pt}Term{\isachardot}{\kern0pt}closed}\ \isavar{R}{\isacharsemicolon}{\kern0pt}\ \isaconst{wft}\ \isavar{F}{\isacharsemicolon}{\kern0pt}\ \isaconst{wft}\ \isavar{od}{\isacharsemicolon}{\kern0pt}\ \isaconst{wft}\ \isavar{lt}{\isacharsemicolon}{\kern0pt}\ \isaconst{wft}\ \isavar{R}{\isacharsemicolon}{\kern0pt}\ \isaconst{entails}\ {\isasymemptyset}\ {\isacharparenleft}{\kern0pt}\isaconst{gzItTF}\ \isavar{F}{\isacharparenright}{\kern0pt}{\isacharsemicolon}{\kern0pt}\ \isaconst{entails}\ {\isasymemptyset}\ {\isacharparenleft}{\kern0pt}\isactrlbold A\ \isactrlbold {\isasymcdot}\ {\isacharparenleft}{\kern0pt}\isactrlbold {\isasymlambda}{\isacharparenleft}{\kern0pt}\isavar{od}\ \isactrlbold {\isasymcdot}\ \isactrlbold v\isactrlsub {\isadigit{0}}\ \isactrlbold N{\isacharparenright}{\kern0pt}{\isacharparenright}{\kern0pt}{\isacharparenright}{\kern0pt}{\isacharsemicolon}{\kern0pt}\ \isaconst{entails}\ {\isasymemptyset}\ {\isacharparenleft}{\kern0pt}\isaconst{gzCmpR}\ \isavar{R}\ \isavar{lt}{\isacharparenright}{\kern0pt}{\isacharsemicolon}{\kern0pt}\ \isaconst{wfcW}\ {\isacharparenleft}{\kern0pt}\isaconst{wftx}\ \isafree{E}{\isacharparenright}{\kern0pt}\ \isavar{{\isasymGamma}}{\isacharsemicolon}{\kern0pt}\ \isavar{{\isasymGamma}}\ {\isasymturnstile}\ \isaconst{trmWF}\ \isaconst{trmNatD}\ \isavar{R}{\isasymrbrakk}\ {\isasymLongrightarrow}\ \isavar{{\isasymGamma}}\ {\isasymturnstile}\ \isaconst{gzTIF}\ \isavar{F}\ \isavar{od}\ \isavar{lt}}%
}%
\SNIP{SIGA-Paper-Statements:thm:sgc-ConOf-of-gentzen-0}{%
\isakeywordONE{thm}\isamarkupfalse%
\ sgc{\isacharunderscore}{\kern0pt}ConOf{\isacharunderscore}{\kern0pt}of{\isacharunderscore}{\kern0pt}gentzen%
\isanewline%
}%
\SNIP{SIGA-Paper-Statements:thm:sgc-ConOf-of-gentzen-1}{%
\isa{{\isasymlbrakk}\isaconst{gzKit}\ \isavar{Chk}\ \isavar{Fr}\ \isavar{Af}\ \isavar{bad}{\isacharsemicolon}{\kern0pt}\ \isaconst{entails}\ {\isasymemptyset}\ {\isacharparenleft}{\kern0pt}\isaconst{gzSafeF}\ \isavar{Chk}\ \isavar{Fr}\ \isavar{bad}{\isacharparenright}{\kern0pt}{\isacharsemicolon}{\kern0pt}\ \isaconst{GRedA}\ \isavar{Chk}\ \isavar{Fr}\ \isavar{Af}\ \isavar{r}\ \isavar{od}\ \isavar{lt}{\isacharsemicolon}{\kern0pt}\ \isaconst{gzIterA}\ \isavar{Fr}\ \isavar{F}\ \isavar{r}{\isacharsemicolon}{\kern0pt}\ \isaconst{entails}\ {\isasymemptyset}\ {\isacharparenleft}{\kern0pt}\isactrlbold A\ \isactrlbold {\isasymcdot}\ {\isacharparenleft}{\kern0pt}\isactrlbold {\isasymlambda}{\isacharparenleft}{\kern0pt}\isavar{od}\ \isactrlbold {\isasymcdot}\ \isactrlbold v\isactrlsub {\isadigit{0}}\ \isactrlbold N{\isacharparenright}{\kern0pt}{\isacharparenright}{\kern0pt}{\isacharparenright}{\kern0pt}{\isacharsemicolon}{\kern0pt}\ \isaconst{entails}\ {\isasymemptyset}\ {\isacharparenleft}{\kern0pt}\isaconst{gzCmpR}\ \isavar{R}\ \isavar{lt}{\isacharparenright}{\kern0pt}{\isacharsemicolon}{\kern0pt}\ \isaconst{Syntax{\isacharunderscore}{\kern0pt}Term{\isachardot}{\kern0pt}closed}\ \isavar{R}{\isacharsemicolon}{\kern0pt}\ \isaconst{wft}\ \isavar{R}{\isacharsemicolon}{\kern0pt}\ {\isasymemptyset}\ {\isasymturnstile}\ \isaconst{trmWF}\ \isaconst{trmNatD}\ \isavar{R}{\isasymrbrakk}\ {\isasymLongrightarrow}\ {\isasymemptyset}\ {\isasymturnstile}\ \isaconst{ConOf}\ \isavar{Chk}\ \isavar{bad}}%
}%
\SNIP{SIGA-Paper-Statements:context:sri-tab+4-0}{%
\isakeywordONE{context}\isamarkupfalse%
\ sri{\isacharunderscore}{\kern0pt}tab%
}%
\SNIP{SIGA-Paper-Statements:thm:sri-c-def+1-0}{%
\isakeywordONE{thm}\isamarkupfalse%
\ sri{\isacharunderscore}{\kern0pt}c{\isacharunderscore}{\kern0pt}def%
\isanewline%
}%
\SNIP{SIGA-Paper-Statements:thm:sri-c-def+1-1}{%
\isa{\isaconst{sri{\isacharunderscore}{\kern0pt}tab}\ \isavar{slt}\ \isavar{sR}\ \isavar{E}\ \isavar{ar}\ \isavar{lv}\ \isavar{ante}\ {\isasymLongrightarrow}\ \isaconst{sri{\isacharunderscore}{\kern0pt}c}\ \isavar{k}\ {\isasymequiv}\ \isaconst{trmOpr}\ \isavar{k}\ {\isadigit{0}}\ {\isacharbrackleft}{\kern0pt}{\isacharbrackright}{\kern0pt}}%
}%
\SNIP{SIGA-Paper-Statements:thm:sri-F-def+1-0}{%
\isakeywordONE{thm}\isamarkupfalse%
\ sri{\isacharunderscore}{\kern0pt}F{\isacharunderscore}{\kern0pt}def%
\isanewline%
}%
\SNIP{SIGA-Paper-Statements:thm:sri-F-def+1-1}{%
\isa{\isaconst{sri{\isacharunderscore}{\kern0pt}tab}\ \isavar{slt}\ \isavar{sR}\ \isavar{E}\ \isavar{ar}\ \isavar{lv}\ \isavar{ante}\ {\isasymLongrightarrow}\ \isaconst{sri{\isacharunderscore}{\kern0pt}F}\ \isavar{k}\ \isavar{ts}\ \isavar{b}\ {\isasymequiv}\ \isaconst{app{\isacharunderscore}{\kern0pt}spine}\ {\isacharparenleft}{\kern0pt}\isaconst{sri{\isacharunderscore}{\kern0pt}c}\ \isavar{k}{\isacharparenright}{\kern0pt}\ {\isacharparenleft}{\kern0pt}\isavar{ts}\ {\isacharat}{\kern0pt}\ {\isacharbrackleft}{\kern0pt}\isavar{b}{\isacharbrackright}{\kern0pt}{\isacharparenright}{\kern0pt}}%
}%
\SNIP{SIGA-Paper-Statements:thm:sri-II+1-0}{%
\isakeywordONE{thm}\isamarkupfalse%
\ sri{\isacharunderscore}{\kern0pt}II%
\isanewline%
}%
\SNIP{SIGA-Paper-Statements:thm:sri-II+1-1}{%
\isa{{\isasymlbrakk}\isaconst{sri{\isacharunderscore}{\kern0pt}tab}\ \isavar{slt}\ \isavar{sR}\ \isavar{E}\ \isavar{ar}\ \isavar{lv}\ \isavar{ante}{\isacharsemicolon}{\kern0pt}\ \isavar{k}\ {\isasymin}\ \isavar{E}{\isacharsemicolon}{\kern0pt}\ \isaconst{length}\ \isavar{ts}\ {\isacharequal}{\kern0pt}\ \isavar{ar}\ \isavar{k}{\isacharsemicolon}{\kern0pt}\ \isaconst{wftx}\ \isavar{E}\ {\isacharparenleft}{\kern0pt}\isaconst{sri{\isacharunderscore}{\kern0pt}F}\ \isavar{k}\ \isavar{ts}\ \isavar{b}{\isacharparenright}{\kern0pt}{\isacharsemicolon}{\kern0pt}\ {\isasymforall}\isabound{t}{\isasymin}\isaconst{set}\ \isavar{ts}{\isachardot}{\kern0pt}\ \isavar{P}\ {\isasymC}{\isasymlbrakk}\isavar{{\isasymGamma}}\ {\isasymturnstile}\ \isabound{t}\ \isactrlbold N{\isasymrbrakk}{\isacharsemicolon}{\kern0pt}\ \isavar{P}\ {\isasymC}{\isasymlbrakk}\isavar{ante}\ \isavar{k}\ \isavar{ts}\ {\isasymtriangleright}\ \isavar{{\isasymGamma}}\ {\isasymturnstile}\ \isavar{b}{\isasymrbrakk}{\isasymrbrakk}\ {\isasymLongrightarrow}\ \isaconst{sri{\isacharunderscore}{\kern0pt}tab{\isachardot}{\kern0pt}sri{\isacharunderscore}{\kern0pt}I}\ \isavar{E}\ \isavar{ar}\ \isavar{ante}\ \isavar{P}\ \isavar{{\isasymGamma}}\ {\isacharparenleft}{\kern0pt}\isaconst{sri{\isacharunderscore}{\kern0pt}F}\ \isavar{k}\ \isavar{ts}\ \isavar{b}{\isacharparenright}{\kern0pt}}%
}%
\SNIP{SIGA-Paper-Statements:thm:sri-EI+1-0}{%
\isakeywordONE{thm}\isamarkupfalse%
\ sri{\isacharunderscore}{\kern0pt}EI%
\isanewline%
}%
\SNIP{SIGA-Paper-Statements:thm:sri-EI+1-1}{%
\isa{{\isasymlbrakk}\isaconst{sri{\isacharunderscore}{\kern0pt}tab}\ \isavar{slt}\ \isavar{sR}\ \isavar{E}\ \isavar{ar}\ \isavar{lv}\ \isavar{ante}{\isacharsemicolon}{\kern0pt}\ \isavar{k}\ {\isasymin}\ \isavar{E}{\isacharsemicolon}{\kern0pt}\ \isaconst{length}\ \isavar{ts}\ {\isacharequal}{\kern0pt}\ \isavar{ar}\ \isavar{k}{\isacharsemicolon}{\kern0pt}\ \isaconst{wftx}\ \isavar{E}\ {\isacharparenleft}{\kern0pt}\isaconst{sri{\isacharunderscore}{\kern0pt}F}\ \isavar{k}\ \isavar{ts}\ \isavar{b}{\isacharparenright}{\kern0pt}{\isacharsemicolon}{\kern0pt}\ \isavar{P}\ {\isasymC}{\isasymlbrakk}\isavar{{\isasymGamma}}\ {\isasymturnstile}\ \isaconst{sri{\isacharunderscore}{\kern0pt}F}\ \isavar{k}\ \isavar{ts}\ \isavar{b}{\isasymrbrakk}{\isacharsemicolon}{\kern0pt}\ \isavar{P}\ {\isasymC}{\isasymlbrakk}\isavar{{\isasymGamma}}\ {\isasymturnstile}\ \isavar{ante}\ \isavar{k}\ \isavar{ts}{\isasymrbrakk}{\isasymrbrakk}\ {\isasymLongrightarrow}\ \isaconst{sri{\isacharunderscore}{\kern0pt}tab{\isachardot}{\kern0pt}sri{\isacharunderscore}{\kern0pt}E}\ \isavar{E}\ \isavar{ar}\ \isavar{ante}\ \isavar{P}\ \isavar{{\isasymGamma}}\ \isavar{b}}%
}%
\SNIP{SIGA-Paper-Statements:thm:sri-IBI+1-0}{%
\isakeywordONE{thm}\isamarkupfalse%
\ sri{\isacharunderscore}{\kern0pt}IBI%
\isanewline%
}%
\SNIP{SIGA-Paper-Statements:thm:sri-IBI+1-1}{%
\isa{{\isasymlbrakk}\isaconst{sri{\isacharunderscore}{\kern0pt}tab}\ \isavar{slt}\ \isavar{sR}\ \isavar{E}\ \isavar{ar}\ \isavar{lv}\ \isavar{ante}{\isacharsemicolon}{\kern0pt}\ \isavar{k}\ {\isasymin}\ \isavar{E}{\isacharsemicolon}{\kern0pt}\ \isaconst{length}\ \isavar{ts}\ {\isacharequal}{\kern0pt}\ \isavar{ar}\ \isavar{k}{\isacharsemicolon}{\kern0pt}\ \isaconst{wftx}\ \isavar{E}\ {\isacharparenleft}{\kern0pt}\isaconst{sri{\isacharunderscore}{\kern0pt}F}\ \isavar{k}\ \isavar{ts}\ \isavar{b}{\isacharparenright}{\kern0pt}{\isacharsemicolon}{\kern0pt}\ {\isasymforall}\isabound{t}{\isasymin}\isaconst{set}\ \isavar{ts}{\isachardot}{\kern0pt}\ \isavar{P}\ {\isasymC}{\isasymlbrakk}\isavar{{\isasymGamma}}\ {\isasymturnstile}\ \isabound{t}\ \isactrlbold N{\isasymrbrakk}{\isacharsemicolon}{\kern0pt}\ {\isasymforall}\isabound{{\isasymphi}}{\isasymin}\isaconst{set}\ {\isacharparenleft}{\kern0pt}\isavar{bnd}\ \isavar{k}\ \isavar{ts}{\isacharparenright}{\kern0pt}{\isachardot}{\kern0pt}\ \isavar{P}\ {\isasymC}{\isasymlbrakk}\isavar{{\isasymGamma}}\ {\isasymturnstile}\ \isabound{{\isasymphi}}{\isasymrbrakk}{\isacharsemicolon}{\kern0pt}\ \isavar{P}\ {\isasymC}{\isasymlbrakk}\isavar{ante}\ \isavar{k}\ \isavar{ts}\ {\isasymtriangleright}\ \isavar{{\isasymGamma}}\ {\isasymturnstile}\ \isavar{b}{\isasymrbrakk}{\isasymrbrakk}\ {\isasymLongrightarrow}\ \isaconst{sri{\isacharunderscore}{\kern0pt}tab{\isachardot}{\kern0pt}sri{\isacharunderscore}{\kern0pt}IB}\ \isavar{E}\ \isavar{ar}\ \isavar{ante}\ \isavar{bnd}\ \isavar{P}\ \isavar{{\isasymGamma}}\ {\isacharparenleft}{\kern0pt}\isaconst{sri{\isacharunderscore}{\kern0pt}F}\ \isavar{k}\ \isavar{ts}\ \isavar{b}{\isacharparenright}{\kern0pt}}%
}%
\SNIP{SIGA-Paper-Statements:thm:sri-I-IB+1-0}{%
\isakeywordONE{thm}\isamarkupfalse%
\ sri{\isacharunderscore}{\kern0pt}I{\isacharunderscore}{\kern0pt}IB%
\isanewline%
}%
\SNIP{SIGA-Paper-Statements:thm:sri-I-IB+1-1}{%
\isa{\isaconst{sri{\isacharunderscore}{\kern0pt}tab}\ \isavar{slt}\ \isavar{sR}\ \isavar{E}\ \isavar{ar}\ \isavar{lv}\ \isavar{ante}\ {\isasymLongrightarrow}\ \isaconst{sri{\isacharunderscore}{\kern0pt}tab{\isachardot}{\kern0pt}sri{\isacharunderscore}{\kern0pt}I}\ \isavar{E}\ \isavar{ar}\ \isavar{ante}\ {\isacharequal}{\kern0pt}\ \isaconst{sri{\isacharunderscore}{\kern0pt}tab{\isachardot}{\kern0pt}sri{\isacharunderscore}{\kern0pt}IB}\ \isavar{E}\ \isavar{ar}\ \isavar{ante}\ {\isacharparenleft}{\kern0pt}{\isasymlambda}{\isacharunderscore}{\kern0pt}\ {\isacharunderscore}{\kern0pt}{\isachardot}{\kern0pt}\ {\isacharbrackleft}{\kern0pt}{\isacharbrackright}{\kern0pt}{\isacharparenright}{\kern0pt}}%
}%
\SNIP{SIGA-Paper-Statements:thm:sgf-gfixI+1-0}{%
\isakeywordONE{thm}\isamarkupfalse%
\ sgf{\isacharunderscore}{\kern0pt}gfixI%
\isanewline%
}%
\SNIP{SIGA-Paper-Statements:thm:sgf-gfixI+1-1}{%
\isa{{\isasymlbrakk}\isaconst{sri{\isacharunderscore}{\kern0pt}tab}\ \isavar{slt}\ \isavar{sR}\ \isavar{E}\ \isavar{ar}\ \isavar{lv}\ \isavar{ante}{\isacharsemicolon}{\kern0pt}\ \isaconst{sri{\isacharunderscore}{\kern0pt}tab{\isachardot}{\kern0pt}sgf{\isacharunderscore}{\kern0pt}pos}\ \isavar{E}\ \isavar{ar}\ {\isadigit{1}}\ \isavar{{\isasymPhi}}{\isacharsemicolon}{\kern0pt}\ \isavar{P}\ {\isasymC}{\isasymlbrakk}\isavar{{\isasymGamma}}\ {\isasymturnstile}\ \isaconst{sgf{\isacharunderscore}{\kern0pt}Gfix}\ \isavar{{\isasymPhi}}\ \isactrlbold {\isasymcdot}\ \isavar{x}{\isasymrbrakk}{\isacharsemicolon}{\kern0pt}\ \isavar{P}\ {\isasymC}{\isasymlbrakk}\isaconst{trmVar}\ \isavar{i}\ \isactrlbold N\ {\isasymtriangleright}\ \isaconst{bsub}\ {\isacharparenleft}{\kern0pt}\isaconst{trmVar}\ \isavar{i}{\isacharparenright}{\kern0pt}\ {\isacharparenleft}{\kern0pt}\isaconst{sgf{\isacharunderscore}{\kern0pt}asub}\ {\isacharparenleft}{\kern0pt}\isactrlbold {\isasymlambda}\isavar{c}{\isacharparenright}{\kern0pt}\ \isavar{{\isasymPhi}}{\isacharparenright}{\kern0pt}\ {\isasymtriangleright}\ \isavar{{\isasymGamma}}\ {\isasymturnstile}\ \isaconst{bsub}\ {\isacharparenleft}{\kern0pt}\isaconst{trmVar}\ \isavar{i}{\isacharparenright}{\kern0pt}\ \isavar{c}{\isasymrbrakk}{\isacharsemicolon}{\kern0pt}\ \isavar{P}\ {\isasymC}{\isasymlbrakk}\isavar{{\isasymGamma}}\ {\isasymturnstile}\ \isavar{x}\ \isactrlbold N{\isasymrbrakk}{\isacharsemicolon}{\kern0pt}\ \isaconst{wftx}\ \isavar{E}\ \isavar{{\isasymPhi}}{\isacharsemicolon}{\kern0pt}\ \isaconst{wftx}\ \isavar{E}\ \isavar{c}{\isacharsemicolon}{\kern0pt}\ {\isasymnot}\ \isaconst{free}\ \isavar{i}\ \isavar{{\isasymGamma}}{\isacharsemicolon}{\kern0pt}\ {\isasymnot}\ \isaconst{free}\ \isavar{i}\ {\isacharparenleft}{\kern0pt}\isactrlbold {\isasymlambda}\isavar{c}{\isacharparenright}{\kern0pt}{\isacharsemicolon}{\kern0pt}\ {\isasymnot}\ \isaconst{free}\ \isavar{i}\ {\isacharparenleft}{\kern0pt}\isactrlbold {\isasymlambda}{\isacharparenleft}{\kern0pt}\isactrlbold {\isasymlambda}\isavar{{\isasymPhi}}{\isacharparenright}{\kern0pt}{\isacharparenright}{\kern0pt}{\isasymrbrakk}\ {\isasymLongrightarrow}\ \isaconst{sri{\isacharunderscore}{\kern0pt}tab{\isachardot}{\kern0pt}sgf{\isacharunderscore}{\kern0pt}gfix}\ \isavar{E}\ \isavar{ar}\ \isavar{P}\ \isavar{{\isasymGamma}}\ {\isacharparenleft}{\kern0pt}\isaconst{bsub}\ \isavar{x}\ \isavar{c}{\isacharparenright}{\kern0pt}}%
}%
\SNIP{SIGA-Paper-Statements:thm:sgf-pos-nf+1-0}{%
\isakeywordONE{thm}\isamarkupfalse%
\ sgf{\isacharunderscore}{\kern0pt}pos{\isacharunderscore}{\kern0pt}nf%
\isanewline%
}%
\SNIP{SIGA-Paper-Statements:thm:sgf-pos-nf+1-1}{%
\isa{{\isasymlbrakk}\isaconst{sri{\isacharunderscore}{\kern0pt}tab}\ \isavar{slt}\ \isavar{sR}\ \isavar{E}\ \isavar{ar}\ \isavar{lv}\ \isavar{ante}{\isacharsemicolon}{\kern0pt}\ {\isasymnot}\ \isaconst{free}\ \isavar{k}\ \isavar{t}{\isasymrbrakk}\ {\isasymLongrightarrow}\ \isaconst{sri{\isacharunderscore}{\kern0pt}tab{\isachardot}{\kern0pt}sgf{\isacharunderscore}{\kern0pt}pos}\ \isavar{E}\ \isavar{ar}\ \isavar{k}\ \isavar{t}}%
}%
\SNIP{SIGA-Paper-Statements:thm:sgf-pos-app+1-0}{%
\isakeywordONE{thm}\isamarkupfalse%
\ sgf{\isacharunderscore}{\kern0pt}pos{\isacharunderscore}{\kern0pt}app%
\isanewline%
}%
\SNIP{SIGA-Paper-Statements:thm:sgf-pos-app+1-1}{%
\isa{{\isasymlbrakk}\isaconst{sri{\isacharunderscore}{\kern0pt}tab}\ \isavar{slt}\ \isavar{sR}\ \isavar{E}\ \isavar{ar}\ \isavar{lv}\ \isavar{ante}{\isacharsemicolon}{\kern0pt}\ \isaconst{sgf{\isacharunderscore}{\kern0pt}slot}\ \isavar{k}\ \isavar{u}{\isasymrbrakk}\ {\isasymLongrightarrow}\ \isaconst{sri{\isacharunderscore}{\kern0pt}tab{\isachardot}{\kern0pt}sgf{\isacharunderscore}{\kern0pt}pos}\ \isavar{E}\ \isavar{ar}\ \isavar{k}\ {\isacharparenleft}{\kern0pt}\isaconst{trmVar}\ \isavar{k}\ \isactrlbold {\isasymcdot}\ \isavar{u}{\isacharparenright}{\kern0pt}}%
}%
\SNIP{SIGA-Paper-Statements:thm:sgf-pos-or+1-0}{%
\isakeywordONE{thm}\isamarkupfalse%
\ sgf{\isacharunderscore}{\kern0pt}pos{\isacharunderscore}{\kern0pt}or%
\isanewline%
}%
\SNIP{SIGA-Paper-Statements:thm:sgf-pos-or+1-1}{%
\isa{{\isasymlbrakk}\isaconst{sri{\isacharunderscore}{\kern0pt}tab}\ \isavar{slt}\ \isavar{sR}\ \isavar{E}\ \isavar{ar}\ \isavar{lv}\ \isavar{ante}{\isacharsemicolon}{\kern0pt}\ \isaconst{sri{\isacharunderscore}{\kern0pt}tab{\isachardot}{\kern0pt}sgf{\isacharunderscore}{\kern0pt}pos}\ \isavar{E}\ \isavar{ar}\ \isavar{k}\ \isavar{a}{\isacharsemicolon}{\kern0pt}\ \isaconst{sri{\isacharunderscore}{\kern0pt}tab{\isachardot}{\kern0pt}sgf{\isacharunderscore}{\kern0pt}pos}\ \isavar{E}\ \isavar{ar}\ \isavar{k}\ \isavar{b}{\isasymrbrakk}\ {\isasymLongrightarrow}\ \isaconst{sri{\isacharunderscore}{\kern0pt}tab{\isachardot}{\kern0pt}sgf{\isacharunderscore}{\kern0pt}pos}\ \isavar{E}\ \isavar{ar}\ \isavar{k}\ {\isacharparenleft}{\kern0pt}\isavar{a}\ \isactrlbold {\isasymor}\ \isavar{b}{\isacharparenright}{\kern0pt}}%
}%
\SNIP{SIGA-Paper-Statements:thm:sgf-pos-not+1-0}{%
\isakeywordONE{thm}\isamarkupfalse%
\ sgf{\isacharunderscore}{\kern0pt}pos{\isacharunderscore}{\kern0pt}not%
\isanewline%
}%
\SNIP{SIGA-Paper-Statements:thm:sgf-pos-not+1-1}{%
\isa{{\isasymlbrakk}\isaconst{sri{\isacharunderscore}{\kern0pt}tab}\ \isavar{slt}\ \isavar{sR}\ \isavar{E}\ \isavar{ar}\ \isavar{lv}\ \isavar{ante}{\isacharsemicolon}{\kern0pt}\ \isaconst{sri{\isacharunderscore}{\kern0pt}tab{\isachardot}{\kern0pt}sgf{\isacharunderscore}{\kern0pt}neg}\ \isavar{E}\ \isavar{ar}\ \isavar{k}\ \isavar{a}{\isasymrbrakk}\ {\isasymLongrightarrow}\ \isaconst{sri{\isacharunderscore}{\kern0pt}tab{\isachardot}{\kern0pt}sgf{\isacharunderscore}{\kern0pt}pos}\ \isavar{E}\ \isavar{ar}\ \isavar{k}\ {\isacharparenleft}{\kern0pt}\isactrlbold {\isasymnot}\isavar{a}{\isacharparenright}{\kern0pt}}%
}%
\SNIP{SIGA-Paper-Statements:thm:sgf-pos-all+1-0}{%
\isakeywordONE{thm}\isamarkupfalse%
\ sgf{\isacharunderscore}{\kern0pt}pos{\isacharunderscore}{\kern0pt}all%
\isanewline%
}%
\SNIP{SIGA-Paper-Statements:thm:sgf-pos-all+1-1}{%
\isa{{\isasymlbrakk}\isaconst{sri{\isacharunderscore}{\kern0pt}tab}\ \isavar{slt}\ \isavar{sR}\ \isavar{E}\ \isavar{ar}\ \isavar{lv}\ \isavar{ante}{\isacharsemicolon}{\kern0pt}\ \isaconst{sri{\isacharunderscore}{\kern0pt}tab{\isachardot}{\kern0pt}sgf{\isacharunderscore}{\kern0pt}pos}\ \isavar{E}\ \isavar{ar}\ {\isacharparenleft}{\kern0pt}\isaconst{Suc}\ \isavar{k}{\isacharparenright}{\kern0pt}\ \isavar{b}{\isasymrbrakk}\ {\isasymLongrightarrow}\ \isaconst{sri{\isacharunderscore}{\kern0pt}tab{\isachardot}{\kern0pt}sgf{\isacharunderscore}{\kern0pt}pos}\ \isavar{E}\ \isavar{ar}\ \isavar{k}\ {\isacharparenleft}{\kern0pt}\isactrlbold A\ \isactrlbold {\isasymcdot}\ {\isacharparenleft}{\kern0pt}\isactrlbold {\isasymlambda}\isavar{b}{\isacharparenright}{\kern0pt}{\isacharparenright}{\kern0pt}}%
}%
\SNIP{SIGA-Paper-Statements:thm:sgf-pos-ri+1-0}{%
\isakeywordONE{thm}\isamarkupfalse%
\ sgf{\isacharunderscore}{\kern0pt}pos{\isacharunderscore}{\kern0pt}ri%
\isanewline%
}%
\SNIP{SIGA-Paper-Statements:thm:sgf-pos-ri+1-1}{%
\isa{{\isasymlbrakk}\isaconst{sri{\isacharunderscore}{\kern0pt}tab}\ \isavar{slt}\ \isavar{sR}\ \isavar{E}\ \isavar{ar}\ \isavar{lv}\ \isavar{ante}{\isacharsemicolon}{\kern0pt}\ \isavar{k{\isadigit{0}}{\isachardot}{\kern0pt}{\isadigit{0}}}\ {\isasymin}\ \isavar{E}{\isacharsemicolon}{\kern0pt}\ \isaconst{length}\ \isavar{ts}\ {\isacharequal}{\kern0pt}\ \isavar{ar}\ \isavar{k{\isadigit{0}}{\isachardot}{\kern0pt}{\isadigit{0}}}{\isacharsemicolon}{\kern0pt}\ {\isasymforall}\isabound{t}{\isasymin}\isaconst{set}\ \isavar{ts}{\isachardot}{\kern0pt}\ \isaconst{sgf{\isacharunderscore}{\kern0pt}slot}\ \isavar{k}\ \isabound{t}{\isacharsemicolon}{\kern0pt}\ \isaconst{sri{\isacharunderscore}{\kern0pt}tab{\isachardot}{\kern0pt}sgf{\isacharunderscore}{\kern0pt}pos}\ \isavar{E}\ \isavar{ar}\ \isavar{k}\ \isavar{b}{\isasymrbrakk}\ {\isasymLongrightarrow}\ \isaconst{sri{\isacharunderscore}{\kern0pt}tab{\isachardot}{\kern0pt}sgf{\isacharunderscore}{\kern0pt}pos}\ \isavar{E}\ \isavar{ar}\ \isavar{k}\ {\isacharparenleft}{\kern0pt}\isaconst{sri{\isacharunderscore}{\kern0pt}F}\ \isavar{k{\isadigit{0}}{\isachardot}{\kern0pt}{\isadigit{0}}}\ \isavar{ts}\ \isavar{b}{\isacharparenright}{\kern0pt}}%
}%
\SNIP{SIGA-Paper-Statements:thm:sgf-neg-nf+1-0}{%
\isakeywordONE{thm}\isamarkupfalse%
\ sgf{\isacharunderscore}{\kern0pt}neg{\isacharunderscore}{\kern0pt}nf%
\isanewline%
}%
\SNIP{SIGA-Paper-Statements:thm:sgf-neg-nf+1-1}{%
\isa{{\isasymlbrakk}\isaconst{sri{\isacharunderscore}{\kern0pt}tab}\ \isavar{slt}\ \isavar{sR}\ \isavar{E}\ \isavar{ar}\ \isavar{lv}\ \isavar{ante}{\isacharsemicolon}{\kern0pt}\ {\isasymnot}\ \isaconst{free}\ \isavar{k}\ \isavar{t}{\isasymrbrakk}\ {\isasymLongrightarrow}\ \isaconst{sri{\isacharunderscore}{\kern0pt}tab{\isachardot}{\kern0pt}sgf{\isacharunderscore}{\kern0pt}neg}\ \isavar{E}\ \isavar{ar}\ \isavar{k}\ \isavar{t}}%
}%
\SNIP{SIGA-Paper-Statements:thm:sgf-neg-or+1-0}{%
\isakeywordONE{thm}\isamarkupfalse%
\ sgf{\isacharunderscore}{\kern0pt}neg{\isacharunderscore}{\kern0pt}or%
\isanewline%
}%
\SNIP{SIGA-Paper-Statements:thm:sgf-neg-or+1-1}{%
\isa{{\isasymlbrakk}\isaconst{sri{\isacharunderscore}{\kern0pt}tab}\ \isavar{slt}\ \isavar{sR}\ \isavar{E}\ \isavar{ar}\ \isavar{lv}\ \isavar{ante}{\isacharsemicolon}{\kern0pt}\ \isaconst{sri{\isacharunderscore}{\kern0pt}tab{\isachardot}{\kern0pt}sgf{\isacharunderscore}{\kern0pt}neg}\ \isavar{E}\ \isavar{ar}\ \isavar{k}\ \isavar{a}{\isacharsemicolon}{\kern0pt}\ \isaconst{sri{\isacharunderscore}{\kern0pt}tab{\isachardot}{\kern0pt}sgf{\isacharunderscore}{\kern0pt}neg}\ \isavar{E}\ \isavar{ar}\ \isavar{k}\ \isavar{b}{\isasymrbrakk}\ {\isasymLongrightarrow}\ \isaconst{sri{\isacharunderscore}{\kern0pt}tab{\isachardot}{\kern0pt}sgf{\isacharunderscore}{\kern0pt}neg}\ \isavar{E}\ \isavar{ar}\ \isavar{k}\ {\isacharparenleft}{\kern0pt}\isavar{a}\ \isactrlbold {\isasymor}\ \isavar{b}{\isacharparenright}{\kern0pt}}%
}%
\SNIP{SIGA-Paper-Statements:thm:sgf-neg-not+1-0}{%
\isakeywordONE{thm}\isamarkupfalse%
\ sgf{\isacharunderscore}{\kern0pt}neg{\isacharunderscore}{\kern0pt}not%
\isanewline%
}%
\SNIP{SIGA-Paper-Statements:thm:sgf-neg-not+1-1}{%
\isa{{\isasymlbrakk}\isaconst{sri{\isacharunderscore}{\kern0pt}tab}\ \isavar{slt}\ \isavar{sR}\ \isavar{E}\ \isavar{ar}\ \isavar{lv}\ \isavar{ante}{\isacharsemicolon}{\kern0pt}\ \isaconst{sri{\isacharunderscore}{\kern0pt}tab{\isachardot}{\kern0pt}sgf{\isacharunderscore}{\kern0pt}pos}\ \isavar{E}\ \isavar{ar}\ \isavar{k}\ \isavar{a}{\isasymrbrakk}\ {\isasymLongrightarrow}\ \isaconst{sri{\isacharunderscore}{\kern0pt}tab{\isachardot}{\kern0pt}sgf{\isacharunderscore}{\kern0pt}neg}\ \isavar{E}\ \isavar{ar}\ \isavar{k}\ {\isacharparenleft}{\kern0pt}\isactrlbold {\isasymnot}\isavar{a}{\isacharparenright}{\kern0pt}}%
}%
\SNIP{SIGA-Paper-Statements:thm:sgf-neg-all+1-0}{%
\isakeywordONE{thm}\isamarkupfalse%
\ sgf{\isacharunderscore}{\kern0pt}neg{\isacharunderscore}{\kern0pt}all%
\isanewline%
}%
\SNIP{SIGA-Paper-Statements:thm:sgf-neg-all+1-1}{%
\isa{{\isasymlbrakk}\isaconst{sri{\isacharunderscore}{\kern0pt}tab}\ \isavar{slt}\ \isavar{sR}\ \isavar{E}\ \isavar{ar}\ \isavar{lv}\ \isavar{ante}{\isacharsemicolon}{\kern0pt}\ \isaconst{sri{\isacharunderscore}{\kern0pt}tab{\isachardot}{\kern0pt}sgf{\isacharunderscore}{\kern0pt}neg}\ \isavar{E}\ \isavar{ar}\ {\isacharparenleft}{\kern0pt}\isaconst{Suc}\ \isavar{k}{\isacharparenright}{\kern0pt}\ \isavar{b}{\isasymrbrakk}\ {\isasymLongrightarrow}\ \isaconst{sri{\isacharunderscore}{\kern0pt}tab{\isachardot}{\kern0pt}sgf{\isacharunderscore}{\kern0pt}neg}\ \isavar{E}\ \isavar{ar}\ \isavar{k}\ {\isacharparenleft}{\kern0pt}\isactrlbold A\ \isactrlbold {\isasymcdot}\ {\isacharparenleft}{\kern0pt}\isactrlbold {\isasymlambda}\isavar{b}{\isacharparenright}{\kern0pt}{\isacharparenright}{\kern0pt}}%
}%
\SNIP{SIGA-Paper-Statements:thm:sdt-gfixRI+1-0}{%
\isakeywordONE{thm}\isamarkupfalse%
\ sdt{\isacharunderscore}{\kern0pt}gfixRI%
\isanewline%
}%
\SNIP{SIGA-Paper-Statements:thm:sdt-gfixRI+1-1}{%
\isa{{\isasymlbrakk}\isaconst{sri{\isacharunderscore}{\kern0pt}tab}\ \isavar{slt}\ \isavar{sR}\ \isavar{E}\ \isavar{ar}\ \isavar{lv}\ \isavar{ante}{\isacharsemicolon}{\kern0pt}\ \isaconst{sgf{\isacharunderscore}{\kern0pt}posR}\ {\isadigit{1}}\ \isavar{{\isasymPhi}}{\isacharsemicolon}{\kern0pt}\ \isavar{P}\ {\isasymC}{\isasymlbrakk}\isavar{{\isasymGamma}}\ {\isasymturnstile}\ \isaconst{sgf{\isacharunderscore}{\kern0pt}Gfix}\ \isavar{{\isasymPhi}}\ \isactrlbold {\isasymcdot}\ \isavar{x}{\isasymrbrakk}{\isacharsemicolon}{\kern0pt}\ \isavar{P}\ {\isasymC}{\isasymlbrakk}\isaconst{trmVar}\ \isavar{i}\ \isactrlbold N\ {\isasymtriangleright}\ \isaconst{bsub}\ {\isacharparenleft}{\kern0pt}\isaconst{trmVar}\ \isavar{i}{\isacharparenright}{\kern0pt}\ {\isacharparenleft}{\kern0pt}\isaconst{sgf{\isacharunderscore}{\kern0pt}asub}\ {\isacharparenleft}{\kern0pt}\isactrlbold {\isasymlambda}\isavar{c}{\isacharparenright}{\kern0pt}\ \isavar{{\isasymPhi}}{\isacharparenright}{\kern0pt}\ {\isasymtriangleright}\ \isavar{{\isasymGamma}}\ {\isasymturnstile}\ \isaconst{bsub}\ {\isacharparenleft}{\kern0pt}\isaconst{trmVar}\ \isavar{i}{\isacharparenright}{\kern0pt}\ \isavar{c}{\isasymrbrakk}{\isacharsemicolon}{\kern0pt}\ \isavar{P}\ {\isasymC}{\isasymlbrakk}\isavar{{\isasymGamma}}\ {\isasymturnstile}\ \isavar{x}\ \isactrlbold N{\isasymrbrakk}{\isacharsemicolon}{\kern0pt}\ \isaconst{wftx}\ \isavar{E}\ \isavar{{\isasymPhi}}{\isacharsemicolon}{\kern0pt}\ \isaconst{wftx}\ \isavar{E}\ \isavar{c}{\isacharsemicolon}{\kern0pt}\ {\isasymnot}\ \isaconst{free}\ \isavar{i}\ \isavar{{\isasymGamma}}{\isacharsemicolon}{\kern0pt}\ {\isasymnot}\ \isaconst{free}\ \isavar{i}\ {\isacharparenleft}{\kern0pt}\isactrlbold {\isasymlambda}\isavar{c}{\isacharparenright}{\kern0pt}{\isacharsemicolon}{\kern0pt}\ {\isasymnot}\ \isaconst{free}\ \isavar{i}\ {\isacharparenleft}{\kern0pt}\isactrlbold {\isasymlambda}{\isacharparenleft}{\kern0pt}\isactrlbold {\isasymlambda}\isavar{{\isasymPhi}}{\isacharparenright}{\kern0pt}{\isacharparenright}{\kern0pt}{\isasymrbrakk}\ {\isasymLongrightarrow}\ \isaconst{sri{\isacharunderscore}{\kern0pt}tab{\isachardot}{\kern0pt}sdt{\isacharunderscore}{\kern0pt}gfixR}\ \isavar{E}\ \isavar{P}\ \isavar{{\isasymGamma}}\ {\isacharparenleft}{\kern0pt}\isaconst{bsub}\ \isavar{x}\ \isavar{c}{\isacharparenright}{\kern0pt}}%
}%
\SNIP{SIGA-Paper-Statements:thm:sgf-pos-noRI-iff+1-0}{%
\isakeywordONE{thm}\isamarkupfalse%
\ sgf{\isacharunderscore}{\kern0pt}pos{\isacharunderscore}{\kern0pt}noRI{\isacharunderscore}{\kern0pt}iff%
\isanewline%
}%
\SNIP{SIGA-Paper-Statements:thm:sgf-pos-noRI-iff+1-1}{%
\isa{\isaconst{sri{\isacharunderscore}{\kern0pt}tab}\ \isavar{slt}\ \isavar{sR}\ \isavar{E}\ \isavar{ar}\ \isavar{lv}\ \isavar{ante}\ {\isasymLongrightarrow}\ \isaconst{sgf{\isacharunderscore}{\kern0pt}posR}\ \isavar{k}\ \isavar{t}\ {\isacharequal}{\kern0pt}\ \isaconst{sgf{\isacharunderscore}{\kern0pt}iga{\isacharunderscore}{\kern0pt}pos}\ \isavar{k}\ \isavar{t}}%
}%
\SNIP{SIGA-Paper-Statements:thm:sdt-decided-def+1-0}{%
\isakeywordONE{thm}\isamarkupfalse%
\ sdt{\isacharunderscore}{\kern0pt}decided{\isacharunderscore}{\kern0pt}def%
\isanewline%
}%
\SNIP{SIGA-Paper-Statements:thm:sdt-decided-def+1-1}{%
\isa{\isaconst{sri{\isacharunderscore}{\kern0pt}tab}\ \isavar{slt}\ \isavar{sR}\ \isavar{E}\ \isavar{ar}\ \isavar{lv}\ \isavar{ante}\ {\isasymLongrightarrow}\ \isaconst{sri{\isacharunderscore}{\kern0pt}tab{\isachardot}{\kern0pt}sdt{\isacharunderscore}{\kern0pt}decided}\ \isavar{E}\ \isavar{ar}\ \isavar{ante}\ \isavar{ent}\ {\isacharequal}{\kern0pt}\ {\isacharparenleft}{\kern0pt}{\isasymforall}\isabound{k}\ \isabound{{\isasymGamma}}\ \isabound{ts}{\isachardot}{\kern0pt}\ \isabound{k}\ {\isasymin}\ \isavar{E}\ {\isasymlongrightarrow}\ \isaconst{length}\ \isabound{ts}\ {\isacharequal}{\kern0pt}\ \isavar{ar}\ \isabound{k}\ {\isasymlongrightarrow}\ {\isacharparenleft}{\kern0pt}{\isasymforall}\isabound{t}{\isasymin}\isaconst{set}\ \isabound{ts}{\isachardot}{\kern0pt}\ \isavar{ent}\ \isabound{{\isasymGamma}}\ {\isacharparenleft}{\kern0pt}\isabound{t}\ \isactrlbold N{\isacharparenright}{\kern0pt}{\isacharparenright}{\kern0pt}\ {\isasymlongrightarrow}\ \isavar{ent}\ \isabound{{\isasymGamma}}\ {\isacharparenleft}{\kern0pt}\isavar{ante}\ \isabound{k}\ \isabound{ts}\ \isactrlbold B{\isacharparenright}{\kern0pt}{\isacharparenright}{\kern0pt}}%
}%
\SNIP{SIGA-Paper-Statements:thm:sdt-decidedW-def+1-0}{%
\isakeywordONE{thm}\isamarkupfalse%
\ sdt{\isacharunderscore}{\kern0pt}decidedW{\isacharunderscore}{\kern0pt}def%
\isanewline%
}%
\SNIP{SIGA-Paper-Statements:thm:sdt-decidedW-def+1-1}{%
\isa{\isaconst{sri{\isacharunderscore}{\kern0pt}tab}\ \isavar{slt}\ \isavar{sR}\ \isavar{E}\ \isavar{ar}\ \isavar{lv}\ \isavar{ante}\ {\isasymLongrightarrow}\ \isaconst{sri{\isacharunderscore}{\kern0pt}tab{\isachardot}{\kern0pt}sdt{\isacharunderscore}{\kern0pt}decidedW}\ \isavar{E}\ \isavar{ar}\ \isavar{ante}\ \isavar{ent}\ {\isacharequal}{\kern0pt}\ {\isacharparenleft}{\kern0pt}{\isasymforall}\isabound{k}\ \isabound{{\isasymGamma}}\ \isabound{ts}{\isachardot}{\kern0pt}\ \isabound{k}\ {\isasymin}\ \isavar{E}\ {\isasymlongrightarrow}\ \isaconst{length}\ \isabound{ts}\ {\isacharequal}{\kern0pt}\ \isavar{ar}\ \isabound{k}\ {\isasymlongrightarrow}\ \isaconst{wfc}\ \isabound{{\isasymGamma}}\ {\isasymlongrightarrow}\ {\isacharparenleft}{\kern0pt}{\isasymforall}\isabound{t}{\isasymin}\isaconst{set}\ \isabound{ts}{\isachardot}{\kern0pt}\ \isavar{ent}\ \isabound{{\isasymGamma}}\ {\isacharparenleft}{\kern0pt}\isabound{t}\ \isactrlbold N{\isacharparenright}{\kern0pt}{\isacharparenright}{\kern0pt}\ {\isasymlongrightarrow}\ \isavar{ent}\ \isabound{{\isasymGamma}}\ {\isacharparenleft}{\kern0pt}\isavar{ante}\ \isabound{k}\ \isabound{ts}\ \isactrlbold B{\isacharparenright}{\kern0pt}{\isacharparenright}{\kern0pt}}%
}%
\SNIP{SIGA-Paper-Statements:thm:sds-satA+1-0}{%
\isakeywordONE{thm}\isamarkupfalse%
\ sds{\isacharunderscore}{\kern0pt}satA{\isachardot}{\kern0pt}simps%
\isanewline%
}%
\SNIP{SIGA-Paper-Statements:thm:sds-satA+1-1}{%
\isa{\isaconst{sri{\isacharunderscore}{\kern0pt}tab}\ \isavar{slt}\ \isavar{sR}\ \isavar{E}\ \isavar{ar}\ \isavar{lv}\ \isavar{ante}\ {\isasymLongrightarrow}\ \isaconst{sri{\isacharunderscore}{\kern0pt}tab{\isachardot}{\kern0pt}sds{\isacharunderscore}{\kern0pt}satA}\ \isavar{E}\ \isavar{ar}\ {\isacharparenleft}{\kern0pt}\isaconst{trmVar}\ \isavar{v}{\isacharparenright}{\kern0pt}\ \isavar{n}\ {\isacharequal}{\kern0pt}\ \isaconst{True}\isasep\isanewline
}%
\SNIP{SIGA-Paper-Statements:thm:sds-satA+1-2}{%
\isaconst{sri{\isacharunderscore}{\kern0pt}tab}\ \isavar{slt}\ \isavar{sR}\ \isavar{E}\ \isavar{ar}\ \isavar{lv}\ \isavar{ante}\ {\isasymLongrightarrow}\ \isaconst{sri{\isacharunderscore}{\kern0pt}tab{\isachardot}{\kern0pt}sds{\isacharunderscore}{\kern0pt}satA}\ \isavar{E}\ \isavar{ar}\ {\isacharparenleft}{\kern0pt}\isaconst{trmOpr}\ \isavar{op}\ \isavar{nb}\ \isavar{ts}{\isacharparenright}{\kern0pt}\ \isavar{n}\ {\isacharequal}{\kern0pt}\ {\isacharparenleft}{\kern0pt}if\ \isavar{op}\ {\isacharequal}{\kern0pt}\ {\isasymlbrace}\isaconst{roApp}{\isasymrbrace}\ {\isasymand}\ \isavar{nb}\ {\isacharequal}{\kern0pt}\ {\isadigit{0}}\ {\isasymand}\ \isaconst{length}\ \isavar{ts}\ {\isacharequal}{\kern0pt}\ {\isadigit{2}}\ then\ \isaconst{sri{\isacharunderscore}{\kern0pt}tab{\isachardot}{\kern0pt}sds{\isacharunderscore}{\kern0pt}satA}\ \isavar{E}\ \isavar{ar}\ {\isacharparenleft}{\kern0pt}\isavar{ts}\ {\isacharbang}{\kern0pt}\ {\isadigit{0}}{\isacharparenright}{\kern0pt}\ {\isacharparenleft}{\kern0pt}\isaconst{Suc}\ \isavar{n}{\isacharparenright}{\kern0pt}\ {\isasymand}\ \isaconst{sri{\isacharunderscore}{\kern0pt}tab{\isachardot}{\kern0pt}sds{\isacharunderscore}{\kern0pt}satA}\ \isavar{E}\ \isavar{ar}\ {\isacharparenleft}{\kern0pt}\isavar{ts}\ {\isacharbang}{\kern0pt}\ {\isadigit{1}}{\isacharparenright}{\kern0pt}\ {\isadigit{0}}\ else\ if\ \isavar{op}\ {\isasymin}\ \isavar{E}\ {\isasymand}\ \isavar{nb}\ {\isacharequal}{\kern0pt}\ {\isadigit{0}}\ {\isasymand}\ \isavar{ts}\ {\isacharequal}{\kern0pt}\ {\isacharbrackleft}{\kern0pt}{\isacharbrackright}{\kern0pt}\ then\ \isaconst{Suc}\ {\isacharparenleft}{\kern0pt}\isavar{ar}\ \isavar{op}{\isacharparenright}{\kern0pt}\ {\isasymle}\ \isavar{n}\ else\ {\isasymforall}\isabound{t}{\isasymin}\isaconst{set}\ \isavar{ts}{\isachardot}{\kern0pt}\ \isaconst{sri{\isacharunderscore}{\kern0pt}tab{\isachardot}{\kern0pt}sds{\isacharunderscore}{\kern0pt}satA}\ \isavar{E}\ \isavar{ar}\ \isabound{t}\ {\isadigit{0}}{\isacharparenright}{\kern0pt}}%
}%
\SNIP{SIGA-Paper-Statements:thm:sds-satS-def+1-0}{%
\isakeywordONE{thm}\isamarkupfalse%
\ sds{\isacharunderscore}{\kern0pt}satS{\isacharunderscore}{\kern0pt}def%
\isanewline%
}%
\SNIP{SIGA-Paper-Statements:thm:sds-satS-def+1-1}{%
\isa{\isaconst{sri{\isacharunderscore}{\kern0pt}tab}\ \isavar{slt}\ \isavar{sR}\ \isavar{E}\ \isavar{ar}\ \isavar{lv}\ \isavar{ante}\ {\isasymLongrightarrow}\ \isaconst{sri{\isacharunderscore}{\kern0pt}tab{\isachardot}{\kern0pt}sds{\isacharunderscore}{\kern0pt}satS}\ \isavar{E}\ \isavar{ar}\ \isavar{{\isasymGamma}}\ {\isacharequal}{\kern0pt}\ {\isacharparenleft}{\kern0pt}{\isasymforall}\isabound{a}{\isachardot}{\kern0pt}\ \isabound{a}\ {\isacharbar}{\kern0pt}{\isasymin}{\isacharbar}{\kern0pt}\ \isavar{{\isasymGamma}}\ {\isasymlongrightarrow}\ \isaconst{sri{\isacharunderscore}{\kern0pt}tab{\isachardot}{\kern0pt}sds{\isacharunderscore}{\kern0pt}satA}\ \isavar{E}\ \isavar{ar}\ \isabound{a}\ {\isadigit{0}}{\isacharparenright}{\kern0pt}}%
}%
\SNIP{SIGA-Paper-Statements:thm:sds-N+1-0}{%
\isakeywordONE{thm}\isamarkupfalse%
\ sds{\isacharunderscore}{\kern0pt}N{\isachardot}{\kern0pt}simps%
\isanewline%
}%
\SNIP{SIGA-Paper-Statements:thm:sds-N+1-1}{%
\isa{\isaconst{sri{\isacharunderscore}{\kern0pt}tab}\ \isavar{slt}\ \isavar{sR}\ \isavar{E}\ \isavar{ar}\ \isavar{lv}\ \isavar{ante}\ {\isasymLongrightarrow}\ \isaconst{sri{\isacharunderscore}{\kern0pt}tab{\isachardot}{\kern0pt}sds{\isacharunderscore}{\kern0pt}N}\ \isavar{E}\ \isavar{ar}\ \isavar{ante}\ {\isacharparenleft}{\kern0pt}\isaconst{trmVar}\ \isavar{v}{\isacharparenright}{\kern0pt}\ \isavar{us}\ {\isacharequal}{\kern0pt}\ \isaconst{app{\isacharunderscore}{\kern0pt}spine}\ {\isacharparenleft}{\kern0pt}\isaconst{trmVar}\ \isavar{v}{\isacharparenright}{\kern0pt}\ \isavar{us}\isasep\isanewline
}%
\SNIP{SIGA-Paper-Statements:thm:sds-N+1-2}{%
\isaconst{sri{\isacharunderscore}{\kern0pt}tab}\ \isavar{slt}\ \isavar{sR}\ \isavar{E}\ \isavar{ar}\ \isavar{lv}\ \isavar{ante}\ {\isasymLongrightarrow}\ \isaconst{sri{\isacharunderscore}{\kern0pt}tab{\isachardot}{\kern0pt}sds{\isacharunderscore}{\kern0pt}N}\ \isavar{E}\ \isavar{ar}\ \isavar{ante}\ {\isacharparenleft}{\kern0pt}\isaconst{trmOpr}\ \isavar{op}\ \isavar{nb}\ \isavar{ts}{\isacharparenright}{\kern0pt}\ \isavar{us}\ {\isacharequal}{\kern0pt}\ {\isacharparenleft}{\kern0pt}if\ \isavar{op}\ {\isacharequal}{\kern0pt}\ {\isasymlbrace}\isaconst{roApp}{\isasymrbrace}\ {\isasymand}\ \isavar{nb}\ {\isacharequal}{\kern0pt}\ {\isadigit{0}}\ {\isasymand}\ \isaconst{length}\ \isavar{ts}\ {\isacharequal}{\kern0pt}\ {\isadigit{2}}\ then\ \isaconst{sri{\isacharunderscore}{\kern0pt}tab{\isachardot}{\kern0pt}sds{\isacharunderscore}{\kern0pt}N}\ \isavar{E}\ \isavar{ar}\ \isavar{ante}\ {\isacharparenleft}{\kern0pt}\isavar{ts}\ {\isacharbang}{\kern0pt}\ {\isadigit{0}}{\isacharparenright}{\kern0pt}\ {\isacharparenleft}{\kern0pt}\isaconst{sri{\isacharunderscore}{\kern0pt}tab{\isachardot}{\kern0pt}sds{\isacharunderscore}{\kern0pt}N}\ \isavar{E}\ \isavar{ar}\ \isavar{ante}\ {\isacharparenleft}{\kern0pt}\isavar{ts}\ {\isacharbang}{\kern0pt}\ {\isadigit{1}}{\isacharparenright}{\kern0pt}\ {\isacharbrackleft}{\kern0pt}{\isacharbrackright}{\kern0pt}\ {\isacharhash}{\kern0pt}\ \isavar{us}{\isacharparenright}{\kern0pt}\ else\ if\ \isavar{op}\ {\isasymin}\ \isavar{E}\ {\isasymand}\ \isavar{nb}\ {\isacharequal}{\kern0pt}\ {\isadigit{0}}\ {\isasymand}\ \isavar{ts}\ {\isacharequal}{\kern0pt}\ {\isacharbrackleft}{\kern0pt}{\isacharbrackright}{\kern0pt}\ {\isasymand}\ \isaconst{Suc}\ {\isacharparenleft}{\kern0pt}\isavar{ar}\ \isavar{op}{\isacharparenright}{\kern0pt}\ {\isasymle}\ \isaconst{length}\ \isavar{us}\ then\ \isaconst{app{\isacharunderscore}{\kern0pt}spine}\ {\isacharparenleft}{\kern0pt}\isactrlbold {\isasymnot}\isavar{ante}\ \isavar{op}\ {\isacharparenleft}{\kern0pt}\isaconst{take}\ {\isacharparenleft}{\kern0pt}\isavar{ar}\ \isavar{op}{\isacharparenright}{\kern0pt}\ \isavar{us}{\isacharparenright}{\kern0pt}\ \isactrlbold {\isasymor}\ {\isacharparenleft}{\kern0pt}\isavar{us}\ {\isacharbang}{\kern0pt}\ \isavar{ar}\ \isavar{op}{\isacharparenright}{\kern0pt}{\isacharparenright}{\kern0pt}\ {\isacharparenleft}{\kern0pt}\isaconst{drop}\ {\isacharparenleft}{\kern0pt}\isaconst{Suc}\ {\isacharparenleft}{\kern0pt}\isavar{ar}\ \isavar{op}{\isacharparenright}{\kern0pt}{\isacharparenright}{\kern0pt}\ \isavar{us}{\isacharparenright}{\kern0pt}\ else\ \isaconst{app{\isacharunderscore}{\kern0pt}spine}\ {\isacharparenleft}{\kern0pt}\isaconst{trmOpr}\ \isavar{op}\ \isavar{nb}\ {\isacharparenleft}{\kern0pt}\isaconst{map}\ {\isacharparenleft}{\kern0pt}{\isasymlambda}\isabound{t}{\isachardot}{\kern0pt}\ \isaconst{sri{\isacharunderscore}{\kern0pt}tab{\isachardot}{\kern0pt}sds{\isacharunderscore}{\kern0pt}N}\ \isavar{E}\ \isavar{ar}\ \isavar{ante}\ \isabound{t}\ {\isacharbrackleft}{\kern0pt}{\isacharbrackright}{\kern0pt}{\isacharparenright}{\kern0pt}\ \isavar{ts}{\isacharparenright}{\kern0pt}{\isacharparenright}{\kern0pt}\ \isavar{us}{\isacharparenright}{\kern0pt}}%
}%
\SNIP{SIGA-Paper-Statements:thm:sdsw-sub1+1-0}{%
\isakeywordONE{thm}\isamarkupfalse%
\ sdsw{\isacharunderscore}{\kern0pt}sub{\isadigit{1}}%
\isanewline%
}%
\SNIP{SIGA-Paper-Statements:thm:sdsw-sub1+1-1}{%
\isa{{\isasymlbrakk}\isaconst{sri{\isacharunderscore}{\kern0pt}tab}\ \isavar{slt}\ \isavar{sR}\ \isavar{E}\ \isavar{ar}\ \isavar{lv}\ \isavar{ante}{\isacharsemicolon}{\kern0pt}\ \isavar{P}\ {\isasymC}{\isasymlbrakk}\isavar{{\isasymGamma}}\ {\isasymturnstile}\ \isavar{c}{\isasymrbrakk}{\isacharsemicolon}{\kern0pt}\ \isaconst{wfcW}\ {\isacharparenleft}{\kern0pt}\isaconst{wftx}\ \isavar{E}{\isacharparenright}{\kern0pt}\ \isavar{{\isasymGamma}}{\isacharsemicolon}{\kern0pt}\ \isaconst{wftx}\ \isavar{E}\ \isavar{c}{\isacharsemicolon}{\kern0pt}\ \isaconst{wftx}\ \isavar{E}\ \isavar{s}{\isacharsemicolon}{\kern0pt}\ \isaconst{sri{\isacharunderscore}{\kern0pt}tab{\isachardot}{\kern0pt}sds{\isacharunderscore}{\kern0pt}satA}\ \isavar{E}\ \isavar{ar}\ \isavar{s}\ {\isadigit{0}}{\isasymrbrakk}\ {\isasymLongrightarrow}\ \isaconst{sri{\isacharunderscore}{\kern0pt}tab{\isachardot}{\kern0pt}sds{\isacharunderscore}{\kern0pt}wrows}\ \isavar{E}\ \isavar{ar}\ \isavar{P}\ {\isacharparenleft}{\kern0pt}{\isacharbrackleft}{\kern0pt}\isavar{v}{\isasymZpinj}\isavar{s}{\isacharbrackright}{\kern0pt}\isavar{{\isasymGamma}}{\isacharparenright}{\kern0pt}\ {\isacharparenleft}{\kern0pt}{\isacharbrackleft}{\kern0pt}\isavar{v}{\isasymZpinj}\isavar{s}{\isacharbrackright}{\kern0pt}\isavar{c}{\isacharparenright}{\kern0pt}}%
}%
\SNIP{SIGA-Paper-Statements:thm:sds-usub-def+1-0}{%
\isakeywordONE{thm}\isamarkupfalse%
\ sds{\isacharunderscore}{\kern0pt}usub{\isacharunderscore}{\kern0pt}def%
\isanewline%
}%
\SNIP{SIGA-Paper-Statements:thm:sds-usub-def+1-1}{%
\isa{\isaconst{sri{\isacharunderscore}{\kern0pt}tab}\ \isavar{slt}\ \isavar{sR}\ \isavar{E}\ \isavar{ar}\ \isavar{lv}\ \isavar{ante}\ {\isasymLongrightarrow}\ \isaconst{sri{\isacharunderscore}{\kern0pt}tab{\isachardot}{\kern0pt}sds{\isacharunderscore}{\kern0pt}usub}\ \isavar{E}\ \isavar{ar}\ \isavar{P}\ \isavar{{\isasymGamma}}\ \isavar{c}\ {\isacharequal}{\kern0pt}\ {\isacharparenleft}{\kern0pt}{\isasymexists}\isabound{{\isasymGamma}{\isadigit{1}}}\ \isabound{c{\isadigit{1}}}\ \isabound{v}\ \isabound{s}{\isachardot}{\kern0pt}\ \isavar{P}\ {\isasymC}{\isasymlbrakk}\isabound{{\isasymGamma}{\isadigit{1}}}\ {\isasymturnstile}\ \isabound{c{\isadigit{1}}}{\isasymrbrakk}\ {\isasymand}\ \isaconst{wfcW}\ {\isacharparenleft}{\kern0pt}\isaconst{wftx}\ \isavar{E}{\isacharparenright}{\kern0pt}\ \isabound{{\isasymGamma}{\isadigit{1}}}\ {\isasymand}\ \isaconst{wftx}\ \isavar{E}\ \isabound{c{\isadigit{1}}}\ {\isasymand}\ \isaconst{wftx}\ \isavar{E}\ \isabound{s}\ {\isasymand}\ {\isasymnot}\ \isaconst{sri{\isacharunderscore}{\kern0pt}tab{\isachardot}{\kern0pt}sds{\isacharunderscore}{\kern0pt}satA}\ \isavar{E}\ \isavar{ar}\ \isabound{s}\ {\isadigit{0}}\ {\isasymand}\ \isavar{{\isasymGamma}}\ {\isacharequal}{\kern0pt}\ {\isacharbrackleft}{\kern0pt}\isabound{v}{\isasymZpinj}\isabound{s}{\isacharbrackright}{\kern0pt}\isabound{{\isasymGamma}{\isadigit{1}}}\ {\isasymand}\ \isavar{c}\ {\isacharequal}{\kern0pt}\ {\isacharbrackleft}{\kern0pt}\isabound{v}{\isasymZpinj}\isabound{s}{\isacharbrackright}{\kern0pt}\isabound{c{\isadigit{1}}}{\isacharparenright}{\kern0pt}}%
}%
\SNIP{SIGA-Paper-Statements:context:sri-host+4-0}{%
\isakeywordONE{context}\isamarkupfalse%
\ sri{\isacharunderscore}{\kern0pt}host%
}%
\SNIP{SIGA-Paper-Statements:thm:sri-derives-def+1-0}{%
\isakeywordONE{thm}\isamarkupfalse%
\ sri{\isacharunderscore}{\kern0pt}derives{\isacharunderscore}{\kern0pt}def%
\isanewline%
}%
\SNIP{SIGA-Paper-Statements:thm:sri-derives-def+1-1}{%
\isa{\isaconst{sri{\isacharunderscore}{\kern0pt}host}\ \isavar{slt}\ \isavar{sR}\ \isavar{E}\ \isavar{ar}\ \isavar{lv}\ \isavar{ante}\ \isavar{X}\ {\isasymLongrightarrow}\ \isaconst{sri{\isacharunderscore}{\kern0pt}host{\isachardot}{\kern0pt}sri{\isacharunderscore}{\kern0pt}derives}\ \isavar{E}\ \isavar{ar}\ \isavar{ante}\ \isavar{X}\ \isavar{bnd}\ \isavar{P}\ \isavar{{\isasymGamma}}\ \isavar{c}\ {\isacharequal}{\kern0pt}\ {\isacharparenleft}{\kern0pt}\isavar{P}\ {\isasymD}{\isasymlbrakk}\isavar{{\isasymGamma}}\ {\isasymturnstile}\ \isavar{c}{\isasymrbrakk}\ {\isasymor}\ \isaconst{sri{\isacharunderscore}{\kern0pt}tab{\isachardot}{\kern0pt}sri{\isacharunderscore}{\kern0pt}wrows}\ \isavar{E}\ \isavar{P}\ \isavar{{\isasymGamma}}\ \isavar{c}\ {\isasymor}\ \isaconst{sri{\isacharunderscore}{\kern0pt}tab{\isachardot}{\kern0pt}sri{\isacharunderscore}{\kern0pt}nind}\ \isavar{E}\ \isavar{P}\ \isavar{{\isasymGamma}}\ \isavar{c}\ {\isasymor}\ \isaconst{sri{\isacharunderscore}{\kern0pt}tab{\isachardot}{\kern0pt}sri{\isacharunderscore}{\kern0pt}IB}\ \isavar{E}\ \isavar{ar}\ \isavar{ante}\ \isavar{bnd}\ \isavar{P}\ \isavar{{\isasymGamma}}\ \isavar{c}\ {\isasymor}\ \isaconst{sri{\isacharunderscore}{\kern0pt}tab{\isachardot}{\kern0pt}sri{\isacharunderscore}{\kern0pt}E}\ \isavar{E}\ \isavar{ar}\ \isavar{ante}\ \isavar{P}\ \isavar{{\isasymGamma}}\ \isavar{c}\ {\isasymor}\ \isavar{X}\ \isavar{P}\ \isavar{{\isasymGamma}}\ \isavar{c}{\isacharparenright}{\kern0pt}}%
}%
\SNIP{SIGA-Paper-Statements:thm:rkh-I+1-0}{%
\isakeywordONE{thm}\isamarkupfalse%
\ rkh{\isacharunderscore}{\kern0pt}I%
\isanewline%
}%
\SNIP{SIGA-Paper-Statements:thm:rkh-I+1-1}{%
\isa{{\isasymlbrakk}\isaconst{sri{\isacharunderscore}{\kern0pt}host}\ \isavar{slt}\ \isavar{sR}\ \isavar{E}\ \isavar{ar}\ \isavar{lv}\ \isavar{ante}\ \isavar{X}{\isacharsemicolon}{\kern0pt}\ \isavar{k}\ {\isasymin}\ \isavar{E}{\isacharsemicolon}{\kern0pt}\ \isavar{Kp}\ \isavar{k}{\isasymrbrakk}\ {\isasymLongrightarrow}\ \isaconst{sri{\isacharunderscore}{\kern0pt}host{\isachardot}{\kern0pt}rkh}\ \isavar{E}\ \isavar{ar}\ \isavar{lv}\ \isavar{ante}\ \isavar{X}\ \isavar{bnd}\ \isavar{L}\ \isavar{Kp}\ {\isacharparenleft}{\kern0pt}\isaconst{Suc}\ \isavar{s}{\isacharparenright}{\kern0pt}\ {\isacharparenleft}{\kern0pt}\isaconst{sri{\isacharunderscore}{\kern0pt}c}\ \isavar{k}{\isacharparenright}{\kern0pt}\ {\isacharparenleft}{\kern0pt}\isaconst{rkhI}\ \isavar{k}\ {\isacharbrackleft}{\kern0pt}{\isacharbrackright}{\kern0pt}{\isacharparenright}{\kern0pt}}%
}%
\SNIP{SIGA-Paper-Statements:thm:rkh-Iapp+1-0}{%
\isakeywordONE{thm}\isamarkupfalse%
\ rkh{\isacharunderscore}{\kern0pt}Iapp%
\isanewline%
}%
\SNIP{SIGA-Paper-Statements:thm:rkh-Iapp+1-1}{%
\isa{{\isasymlbrakk}\isaconst{sri{\isacharunderscore}{\kern0pt}host}\ \isavar{slt}\ \isavar{sR}\ \isavar{E}\ \isavar{ar}\ \isavar{lv}\ \isavar{ante}\ \isavar{X}{\isacharsemicolon}{\kern0pt}\ \isaconst{sri{\isacharunderscore}{\kern0pt}host{\isachardot}{\kern0pt}rkh}\ \isavar{E}\ \isavar{ar}\ \isavar{lv}\ \isavar{ante}\ \isavar{X}\ \isavar{bnd}\ \isavar{L}\ \isavar{Kp}\ \isavar{s}\ \isavar{t}\ {\isacharparenleft}{\kern0pt}\isaconst{rkhI}\ \isavar{k}\ \isavar{ts}{\isacharparenright}{\kern0pt}{\isacharsemicolon}{\kern0pt}\ \isaconst{length}\ \isavar{ts}\ {\isacharless}{\kern0pt}\ \isavar{ar}\ \isavar{k}{\isasymrbrakk}\ {\isasymLongrightarrow}\ \isaconst{sri{\isacharunderscore}{\kern0pt}host{\isachardot}{\kern0pt}rkh}\ \isavar{E}\ \isavar{ar}\ \isavar{lv}\ \isavar{ante}\ \isavar{X}\ \isavar{bnd}\ \isavar{L}\ \isavar{Kp}\ {\isacharparenleft}{\kern0pt}\isaconst{Suc}\ \isavar{s}{\isacharparenright}{\kern0pt}\ {\isacharparenleft}{\kern0pt}\isavar{t}\ \isactrlbold {\isasymcdot}\ \isavar{u}{\isacharparenright}{\kern0pt}\ {\isacharparenleft}{\kern0pt}\isaconst{rkhI}\ \isavar{k}\ {\isacharparenleft}{\kern0pt}\isavar{ts}\ {\isacharat}{\kern0pt}\ {\isacharbrackleft}{\kern0pt}\isavar{u}{\isacharbrackright}{\kern0pt}{\isacharparenright}{\kern0pt}{\isacharparenright}{\kern0pt}}%
}%
\SNIP{SIGA-Paper-Statements:thm:rko-riT+1-0}{%
\isakeywordONE{thm}\isamarkupfalse%
\ rko{\isacharunderscore}{\kern0pt}riT%
\isanewline%
}%
\SNIP{SIGA-Paper-Statements:thm:rko-riT+1-1}{%
\isa{{\isasymlbrakk}\isaconst{sri{\isacharunderscore}{\kern0pt}host}\ \isavar{slt}\ \isavar{sR}\ \isavar{E}\ \isavar{ar}\ \isavar{lv}\ \isavar{ante}\ \isavar{X}{\isacharsemicolon}{\kern0pt}\ \isaconst{sri{\isacharunderscore}{\kern0pt}host{\isachardot}{\kern0pt}rkh}\ \isavar{E}\ \isavar{ar}\ \isavar{lv}\ \isavar{ante}\ \isavar{X}\ \isavar{bnd}\ \isavar{L}\ \isavar{Kp}\ \isavar{s}\ \isavar{t}\ {\isacharparenleft}{\kern0pt}\isaconst{rkhI}\ \isavar{k}\ \isavar{ts}{\isacharparenright}{\kern0pt}{\isacharsemicolon}{\kern0pt}\ \isaconst{length}\ \isavar{ts}\ {\isacharequal}{\kern0pt}\ \isavar{ar}\ \isavar{k}{\isacharsemicolon}{\kern0pt}\ \isaconst{length}\ \isavar{ns}\ {\isacharequal}{\kern0pt}\ \isavar{ar}\ \isavar{k}{\isacharsemicolon}{\kern0pt}\ {\isasymforall}\isabound{i}{\isacharless}{\kern0pt}\isavar{ar}\ \isavar{k}{\isachardot}{\kern0pt}\ \isaconst{sri{\isacharunderscore}{\kern0pt}host{\isachardot}{\kern0pt}rko}\ \isavar{E}\ \isavar{ar}\ \isavar{lv}\ \isavar{ante}\ \isavar{X}\ \isavar{bnd}\ \isavar{L}\ \isavar{Kp}\ \isavar{s}\ {\isacharparenleft}{\kern0pt}\isavar{ts}\ {\isacharbang}{\kern0pt}\ \isabound{i}{\isacharparenright}{\kern0pt}\ {\isacharparenleft}{\kern0pt}\isavar{ns}\ {\isacharbang}{\kern0pt}\ \isabound{i}{\isacharparenright}{\kern0pt}{\isacharsemicolon}{\kern0pt}\ {\isasymlbrace}\isavar{P}{\isasymrbrace}\ {\isasymle}\ \isavar{s}{\isacharsemicolon}{\kern0pt}\ \isaconst{prf{\isacharunderscore}{\kern0pt}derives{\isachardot}{\kern0pt}proves}\ {\isacharparenleft}{\kern0pt}\isaconst{sri{\isacharunderscore}{\kern0pt}host{\isachardot}{\kern0pt}sri{\isacharunderscore}{\kern0pt}derives}\ \isavar{E}\ \isavar{ar}\ \isavar{ante}\ \isavar{X}\ \isavar{bnd}{\isacharparenright}{\kern0pt}\ \isavar{P}\ {\isacharbraceleft}{\kern0pt}{\isacharbar}{\kern0pt}\isavar{ante}\ \isavar{k}\ {\isacharparenleft}{\kern0pt}\isaconst{map}\ \isaconst{trm{\isacharunderscore}{\kern0pt}num}\ \isavar{ns}{\isacharparenright}{\kern0pt}{\isacharbar}{\kern0pt}{\isacharbraceright}{\kern0pt}\ \isavar{b}{\isacharsemicolon}{\kern0pt}\ \isavar{L}\ {\isacharparenleft}{\kern0pt}\isavar{lv}\ \isavar{k}{\isacharparenright}{\kern0pt}\ {\isacharparenleft}{\kern0pt}\isavar{ante}\ \isavar{k}\ {\isacharparenleft}{\kern0pt}\isaconst{map}\ \isaconst{trm{\isacharunderscore}{\kern0pt}num}\ \isavar{ns}{\isacharparenright}{\kern0pt}{\isacharparenright}{\kern0pt}\ {\isasymlongrightarrow}\ {\isacharparenleft}{\kern0pt}{\isasymexists}\isabound{s{\isacharprime}{\kern0pt}}{\isachardot}{\kern0pt}\ \isaconst{sri{\isacharunderscore}{\kern0pt}host{\isachardot}{\kern0pt}rko}\ \isavar{E}\ \isavar{ar}\ \isavar{lv}\ \isavar{ante}\ \isavar{X}\ \isavar{bnd}\ \isavar{L}\ \isavar{Kp}\ \isabound{s{\isacharprime}{\kern0pt}}\ \isavar{b}\ {\isasymlbrace}\isaconst{True}{\isasymrbrace}{\isacharparenright}{\kern0pt}{\isasymrbrakk}\ {\isasymLongrightarrow}\ \isaconst{sri{\isacharunderscore}{\kern0pt}host{\isachardot}{\kern0pt}rko}\ \isavar{E}\ \isavar{ar}\ \isavar{lv}\ \isavar{ante}\ \isavar{X}\ \isavar{bnd}\ \isavar{L}\ \isavar{Kp}\ {\isacharparenleft}{\kern0pt}\isaconst{Suc}\ \isavar{s}{\isacharparenright}{\kern0pt}\ {\isacharparenleft}{\kern0pt}\isavar{t}\ \isactrlbold {\isasymcdot}\ \isavar{b}{\isacharparenright}{\kern0pt}\ {\isasymlbrace}\isaconst{True}{\isasymrbrace}}%
}%
\SNIP{SIGA-Paper-Statements:thm:sri-T-def+1-0}{%
\isakeywordONE{thm}\isamarkupfalse%
\ sri{\isacharunderscore}{\kern0pt}T{\isacharunderscore}{\kern0pt}def%
\isanewline%
}%
\SNIP{SIGA-Paper-Statements:thm:sri-T-def+1-1}{%
\isa{\isaconst{sri{\isacharunderscore}{\kern0pt}host}\ \isavar{slt}\ \isavar{sR}\ \isavar{E}\ \isavar{ar}\ \isavar{lv}\ \isavar{ante}\ \isavar{X}\ {\isasymLongrightarrow}\ \isaconst{sri{\isacharunderscore}{\kern0pt}host{\isachardot}{\kern0pt}sri{\isacharunderscore}{\kern0pt}T}\ \isavar{slt}\ \isavar{E}\ \isavar{ar}\ \isavar{lv}\ \isavar{ante}\ \isavar{X}\ \isavar{bnd}\ {\isacharequal}{\kern0pt}\ \isaconst{wfrec}\ {\isacharparenleft}{\kern0pt}\isaconst{sri{\isacharunderscore}{\kern0pt}ord{\isachardot}{\kern0pt}sri{\isacharunderscore}{\kern0pt}lex}\ \isavar{slt}{\isacharparenright}{\kern0pt}\ {\isacharparenleft}{\kern0pt}\isaconst{sri{\isacharunderscore}{\kern0pt}host{\isachardot}{\kern0pt}sri{\isacharunderscore}{\kern0pt}TF}\ \isavar{slt}\ \isavar{E}\ \isavar{ar}\ \isavar{lv}\ \isavar{ante}\ \isavar{X}\ \isavar{bnd}{\isacharparenright}{\kern0pt}}%
}%
\SNIP{SIGA-Paper-Statements:thm:sri-L-def+1-0}{%
\isakeywordONE{thm}\isamarkupfalse%
\ sri{\isacharunderscore}{\kern0pt}L{\isacharunderscore}{\kern0pt}def%
\isanewline%
}%
\SNIP{SIGA-Paper-Statements:thm:sri-L-def+1-1}{%
\isa{\isaconst{sri{\isacharunderscore}{\kern0pt}host}\ \isavar{slt}\ \isavar{sR}\ \isavar{E}\ \isavar{ar}\ \isavar{lv}\ \isavar{ante}\ \isavar{X}\ {\isasymLongrightarrow}\ \isaconst{sri{\isacharunderscore}{\kern0pt}host{\isachardot}{\kern0pt}sri{\isacharunderscore}{\kern0pt}L}\ \isavar{slt}\ \isavar{E}\ \isavar{ar}\ \isavar{lv}\ \isavar{ante}\ \isavar{X}\ \isavar{bnd}\ \isavar{r}\ \isavar{{\isasympsi}}\ {\isasymequiv}\ \isaconst{sri{\isacharunderscore}{\kern0pt}host{\isachardot}{\kern0pt}sri{\isacharunderscore}{\kern0pt}T}\ \isavar{slt}\ \isavar{E}\ \isavar{ar}\ \isavar{lv}\ \isavar{ante}\ \isavar{X}\ \isavar{bnd}\ {\isacharparenleft}{\kern0pt}\isavar{r}{\isacharcomma}{\kern0pt}\ \isaconst{sri{\isacharunderscore}{\kern0pt}host{\isachardot}{\kern0pt}sri{\isacharunderscore}{\kern0pt}lev}\ \isavar{slt}\ \isavar{E}\ \isavar{ar}\ \isavar{lv}\ \isavar{ante}\ \isavar{r}\ \isavar{{\isasympsi}}{\isacharparenright}{\kern0pt}\ \isavar{{\isasympsi}}}%
}%
\SNIP{SIGA-Paper-Statements:thm:sri-wstrue-def+1-0}{%
\isakeywordONE{thm}\isamarkupfalse%
\ sri{\isacharunderscore}{\kern0pt}wstrue{\isacharunderscore}{\kern0pt}def%
\isanewline%
}%
\SNIP{SIGA-Paper-Statements:thm:sri-wstrue-def+1-1}{%
\isa{\isaconst{sri{\isacharunderscore}{\kern0pt}host}\ \isavar{slt}\ \isavar{sR}\ \isavar{E}\ \isavar{ar}\ \isavar{lv}\ \isavar{ante}\ \isavar{X}\ {\isasymLongrightarrow}\ \isaconst{sri{\isacharunderscore}{\kern0pt}host{\isachardot}{\kern0pt}sri{\isacharunderscore}{\kern0pt}wstrue}\ \isavar{slt}\ \isavar{E}\ \isavar{ar}\ \isavar{lv}\ \isavar{ante}\ \isavar{X}\ \isavar{bnd}\ \isavar{{\isasymsigma}}\ \isavar{t}\ {\isasymequiv}\ {\isasymexists}\isabound{s}{\isachardot}{\kern0pt}\ \isaconst{sri{\isacharunderscore}{\kern0pt}host{\isachardot}{\kern0pt}rko}\ \isavar{E}\ \isavar{ar}\ \isavar{lv}\ \isavar{ante}\ \isavar{X}\ \isavar{bnd}\ {\isacharparenleft}{\kern0pt}\isaconst{sri{\isacharunderscore}{\kern0pt}host{\isachardot}{\kern0pt}sri{\isacharunderscore}{\kern0pt}L}\ \isavar{slt}\ \isavar{E}\ \isavar{ar}\ \isavar{lv}\ \isavar{ante}\ \isavar{X}\ \isavar{bnd}{\isacharparenright}{\kern0pt}\ {\isacharparenleft}{\kern0pt}{\isasymlambda}{\isacharunderscore}{\kern0pt}{\isachardot}{\kern0pt}\ \isaconst{True}{\isacharparenright}{\kern0pt}\ \isabound{s}\ {\isacharparenleft}{\kern0pt}\isavar{{\isasymsigma}}\ {\isasymdownharpoonleft}\ \isavar{t}{\isacharparenright}{\kern0pt}\ {\isasymlbrace}\isaconst{True}{\isasymrbrace}}%
}%
\SNIP{SIGA-Paper-Statements:thm:sri-owsjt-def+1-0}{%
\isakeywordONE{thm}\isamarkupfalse%
\ sri{\isacharunderscore}{\kern0pt}owsjt{\isacharunderscore}{\kern0pt}def%
\isanewline%
}%
\SNIP{SIGA-Paper-Statements:thm:sri-owsjt-def+1-1}{%
\isa{\isaconst{sri{\isacharunderscore}{\kern0pt}host}\ \isavar{slt}\ \isavar{sR}\ \isavar{E}\ \isavar{ar}\ \isavar{lv}\ \isavar{ante}\ \isavar{X}\ {\isasymLongrightarrow}\ \isaconst{sri{\isacharunderscore}{\kern0pt}host{\isachardot}{\kern0pt}sri{\isacharunderscore}{\kern0pt}owsjt}\ \isavar{slt}\ \isavar{E}\ \isavar{ar}\ \isavar{lv}\ \isavar{ante}\ \isavar{X}\ \isavar{bnd}\ \isavar{H}\ \isavar{c}\ {\isacharequal}{\kern0pt}\ {\isacharparenleft}{\kern0pt}{\isasymforall}\isabound{{\isasymsigma}}{\isachardot}{\kern0pt}\ \isaconst{sri{\isacharunderscore}{\kern0pt}host{\isachardot}{\kern0pt}sri{\isacharunderscore}{\kern0pt}ws}\ \isavar{E}\ \isabound{{\isasymsigma}}\ {\isasymlongrightarrow}\ \isaconst{sri{\isacharunderscore}{\kern0pt}host{\isachardot}{\kern0pt}sri{\isacharunderscore}{\kern0pt}whsat}\ \isavar{slt}\ \isavar{E}\ \isavar{ar}\ \isavar{lv}\ \isavar{ante}\ \isavar{X}\ \isavar{bnd}\ \isabound{{\isasymsigma}}\ \isavar{H}\ {\isasymlongrightarrow}\ \isaconst{sri{\isacharunderscore}{\kern0pt}host{\isachardot}{\kern0pt}sri{\isacharunderscore}{\kern0pt}wstrue}\ \isavar{slt}\ \isavar{E}\ \isavar{ar}\ \isavar{lv}\ \isavar{ante}\ \isavar{X}\ \isavar{bnd}\ \isabound{{\isasymsigma}}\ \isavar{c}{\isacharparenright}{\kern0pt}}%
}%
\SNIP{SIGA-Paper-Statements:thm:sgv-entR-def+1-0}{%
\isakeywordONE{thm}\isamarkupfalse%
\ sgv{\isacharunderscore}{\kern0pt}entR{\isacharunderscore}{\kern0pt}def%
\isanewline%
}%
\SNIP{SIGA-Paper-Statements:thm:sgv-entR-def+1-1}{%
\isa{\isaconst{sri{\isacharunderscore}{\kern0pt}host}\ \isavar{slt}\ \isavar{sR}\ \isavar{E}\ \isavar{ar}\ \isavar{lv}\ \isavar{ante}\ \isavar{X}\ {\isasymLongrightarrow}\ \isaconst{sri{\isacharunderscore}{\kern0pt}host{\isachardot}{\kern0pt}sgv{\isacharunderscore}{\kern0pt}entR}\ \isavar{E}\ \isavar{ar}\ \isavar{ante}\ \isavar{X}\ \isavar{bnd}\ \isavar{{\isasymGamma}}\ \isavar{c}\ {\isacharequal}{\kern0pt}\ {\isacharparenleft}{\kern0pt}\isaconst{prf{\isacharunderscore}{\kern0pt}derives{\isachardot}{\kern0pt}entails}\ {\isacharparenleft}{\kern0pt}\isaconst{sri{\isacharunderscore}{\kern0pt}host{\isachardot}{\kern0pt}sri{\isacharunderscore}{\kern0pt}derives}\ \isavar{E}\ \isavar{ar}\ \isavar{ante}\ \isavar{X}\ \isavar{bnd}{\isacharparenright}{\kern0pt}\ \isavar{{\isasymGamma}}\ \isavar{c}\ {\isasymand}\ \isaconst{wft}\ \isavar{c}{\isacharparenright}{\kern0pt}}%
}%
\SNIP{SIGA-Paper-Statements:thm:sct-rows-eq+1-0}{%
\isakeywordONE{thm}\isamarkupfalse%
\ sct{\isacharunderscore}{\kern0pt}rows{\isacharunderscore}{\kern0pt}eq%
\isanewline%
}%
\SNIP{SIGA-Paper-Statements:thm:sct-rows-eq+1-1}{%
\isa{\isaconst{sri{\isacharunderscore}{\kern0pt}host}\ \isavar{slt}\ \isavar{sR}\ \isavar{E}\ \isavar{ar}\ \isavar{lv}\ \isavar{ante}\ \isavar{X}\ {\isasymLongrightarrow}\ \isaconst{sri{\isacharunderscore}{\kern0pt}host{\isachardot}{\kern0pt}sri{\isacharunderscore}{\kern0pt}derives}\ \isavar{E}\ \isavar{ar}\ \isavar{ante}\ \isavar{X}\ \isavar{bnd}\ {\isacharequal}{\kern0pt}\ \isaconst{sct{\isacharunderscore}{\kern0pt}derives}\ \isavar{E}\ \isavar{ar}\ \isavar{ante}\ \isavar{X}\ \isavar{bnd}}%
}%
\SNIP{SIGA-Paper-Statements:context:sgf-hostv+1-0}{%
\isakeywordONE{context}\isamarkupfalse%
\ sgf{\isacharunderscore}{\kern0pt}hostv%
}%
\SNIP{SIGA-Paper-Statements:thm:sgf-consistent+1-0}{%
\isakeywordONE{thm}\isamarkupfalse%
\ sgf{\isacharunderscore}{\kern0pt}consistent%
\isanewline%
}%
\SNIP{SIGA-Paper-Statements:thm:sgf-consistent+1-1}{%
\isa{\isaconst{sgf{\isacharunderscore}{\kern0pt}hostv}\ \isavar{slt}\ \isavar{sR}\ \isavar{E}\ \isavar{ar}\ \isavar{lv}\ \isavar{ante}\ {\isasymLongrightarrow}\ {\isasymnot}\ \isaconst{prf{\isacharunderscore}{\kern0pt}derives{\isachardot}{\kern0pt}entails}\ {\isacharparenleft}{\kern0pt}\isaconst{sri{\isacharunderscore}{\kern0pt}host{\isachardot}{\kern0pt}sri{\isacharunderscore}{\kern0pt}derives}\ \isavar{E}\ \isavar{ar}\ \isavar{ante}\ {\isacharparenleft}{\kern0pt}\isaconst{sri{\isacharunderscore}{\kern0pt}tab{\isachardot}{\kern0pt}sgf{\isacharunderscore}{\kern0pt}gfix}\ \isavar{E}\ \isavar{ar}{\isacharparenright}{\kern0pt}\ {\isacharparenleft}{\kern0pt}{\isasymlambda}{\isacharunderscore}{\kern0pt}\ {\isacharunderscore}{\kern0pt}{\isachardot}{\kern0pt}\ {\isacharbrackleft}{\kern0pt}{\isacharbrackright}{\kern0pt}{\isacharparenright}{\kern0pt}{\isacharparenright}{\kern0pt}\ {\isasymemptyset}\ {\isacharparenleft}{\kern0pt}\isactrlbold {\isadigit{0}}\ \isactrlbold {\isacharequal}{\kern0pt}\ \isactrlbold n{\isadigit{1}}{\isacharparenright}{\kern0pt}}%
}%
\SNIP{SIGA-Paper-Statements:thm:sgf-consistent-at+1-0}{%
\isakeywordONE{thm}\isamarkupfalse%
\ sgf{\isacharunderscore}{\kern0pt}consistent{\isacharunderscore}{\kern0pt}at%
\isanewline%
}%
\SNIP{SIGA-Paper-Statements:thm:sgf-consistent-at+1-1}{%
\isa{\isaconst{sgf{\isacharunderscore}{\kern0pt}hostv}\ \isavar{slt}\ \isavar{sR}\ \isavar{E}\ \isavar{ar}\ \isavar{lv}\ \isavar{ante}\ {\isasymLongrightarrow}\ {\isasymnot}\ \isaconst{prf{\isacharunderscore}{\kern0pt}derives{\isachardot}{\kern0pt}entails}\ {\isacharparenleft}{\kern0pt}\isaconst{sri{\isacharunderscore}{\kern0pt}host{\isachardot}{\kern0pt}sri{\isacharunderscore}{\kern0pt}derives}\ \isavar{E}\ \isavar{ar}\ \isavar{ante}\ {\isacharparenleft}{\kern0pt}\isaconst{sri{\isacharunderscore}{\kern0pt}tab{\isachardot}{\kern0pt}sgf{\isacharunderscore}{\kern0pt}gfix}\ \isavar{E}\ \isavar{ar}{\isacharparenright}{\kern0pt}\ \isavar{b}{\isacharparenright}{\kern0pt}\ {\isasymemptyset}\ {\isacharparenleft}{\kern0pt}\isactrlbold {\isadigit{0}}\ \isactrlbold {\isacharequal}{\kern0pt}\ \isactrlbold n{\isadigit{1}}{\isacharparenright}{\kern0pt}}%
}%
\SNIP{SIGA-Paper-Statements:thm:sgf-true-iff+1-0}{%
\isakeywordONE{thm}\isamarkupfalse%
\ sgf{\isacharunderscore}{\kern0pt}true{\isacharunderscore}{\kern0pt}iff%
\isanewline%
}%
\SNIP{SIGA-Paper-Statements:thm:sgf-true-iff+1-1}{%
\isa{{\isasymlbrakk}\isaconst{sgf{\isacharunderscore}{\kern0pt}hostv}\ \isavar{slt}\ \isavar{sR}\ \isavar{E}\ \isavar{ar}\ \isavar{lv}\ \isavar{ante}{\isacharsemicolon}{\kern0pt}\ \isaconst{wftx}\ \isavar{E}\ \isavar{c}{\isasymrbrakk}\ {\isasymLongrightarrow}\ \isaconst{prf{\isacharunderscore}{\kern0pt}derives{\isachardot}{\kern0pt}entails}\ {\isacharparenleft}{\kern0pt}\isaconst{sri{\isacharunderscore}{\kern0pt}host{\isachardot}{\kern0pt}sri{\isacharunderscore}{\kern0pt}derives}\ \isavar{E}\ \isavar{ar}\ \isavar{ante}\ {\isacharparenleft}{\kern0pt}\isaconst{sri{\isacharunderscore}{\kern0pt}tab{\isachardot}{\kern0pt}sgf{\isacharunderscore}{\kern0pt}gfix}\ \isavar{E}\ \isavar{ar}{\isacharparenright}{\kern0pt}\ {\isacharparenleft}{\kern0pt}{\isasymlambda}{\isacharunderscore}{\kern0pt}\ {\isacharunderscore}{\kern0pt}{\isachardot}{\kern0pt}\ {\isacharbrackleft}{\kern0pt}{\isacharbrackright}{\kern0pt}{\isacharparenright}{\kern0pt}{\isacharparenright}{\kern0pt}\ {\isasymemptyset}\ \isavar{c}\ {\isacharequal}{\kern0pt}\ {\isacharparenleft}{\kern0pt}{\isasymexists}\isabound{s}{\isachardot}{\kern0pt}\ \isaconst{sri{\isacharunderscore}{\kern0pt}host{\isachardot}{\kern0pt}rko}\ \isavar{E}\ \isavar{ar}\ \isavar{lv}\ \isavar{ante}\ {\isacharparenleft}{\kern0pt}\isaconst{sri{\isacharunderscore}{\kern0pt}tab{\isachardot}{\kern0pt}sgf{\isacharunderscore}{\kern0pt}gfix}\ \isavar{E}\ \isavar{ar}{\isacharparenright}{\kern0pt}\ {\isacharparenleft}{\kern0pt}{\isasymlambda}{\isacharunderscore}{\kern0pt}\ {\isacharunderscore}{\kern0pt}{\isachardot}{\kern0pt}\ {\isacharbrackleft}{\kern0pt}{\isacharbrackright}{\kern0pt}{\isacharparenright}{\kern0pt}\ {\isacharparenleft}{\kern0pt}\isaconst{sri{\isacharunderscore}{\kern0pt}host{\isachardot}{\kern0pt}sri{\isacharunderscore}{\kern0pt}L}\ \isavar{slt}\ \isavar{E}\ \isavar{ar}\ \isavar{lv}\ \isavar{ante}\ {\isacharparenleft}{\kern0pt}\isaconst{sri{\isacharunderscore}{\kern0pt}tab{\isachardot}{\kern0pt}sgf{\isacharunderscore}{\kern0pt}gfix}\ \isavar{E}\ \isavar{ar}{\isacharparenright}{\kern0pt}\ {\isacharparenleft}{\kern0pt}{\isasymlambda}{\isacharunderscore}{\kern0pt}\ {\isacharunderscore}{\kern0pt}{\isachardot}{\kern0pt}\ {\isacharbrackleft}{\kern0pt}{\isacharbrackright}{\kern0pt}{\isacharparenright}{\kern0pt}{\isacharparenright}{\kern0pt}\ {\isacharparenleft}{\kern0pt}{\isasymlambda}{\isacharunderscore}{\kern0pt}{\isachardot}{\kern0pt}\ \isaconst{True}{\isacharparenright}{\kern0pt}\ \isabound{s}\ \isavar{c}\ {\isasymlbrace}\isaconst{True}{\isasymrbrace}{\isacharparenright}{\kern0pt}}%
}%
\SNIP{SIGA-Paper-Statements:thm:sgf-disj-prop+1-0}{%
\isakeywordONE{thm}\isamarkupfalse%
\ sgf{\isacharunderscore}{\kern0pt}disj{\isacharunderscore}{\kern0pt}prop%
\isanewline%
}%
\SNIP{SIGA-Paper-Statements:thm:sgf-disj-prop+1-1}{%
\isa{{\isasymlbrakk}\isaconst{sgf{\isacharunderscore}{\kern0pt}hostv}\ \isavar{slt}\ \isavar{sR}\ \isavar{E}\ \isavar{ar}\ \isavar{lv}\ \isavar{ante}{\isacharsemicolon}{\kern0pt}\ \isaconst{prf{\isacharunderscore}{\kern0pt}derives{\isachardot}{\kern0pt}entails}\ {\isacharparenleft}{\kern0pt}\isaconst{sri{\isacharunderscore}{\kern0pt}host{\isachardot}{\kern0pt}sri{\isacharunderscore}{\kern0pt}derives}\ \isavar{E}\ \isavar{ar}\ \isavar{ante}\ {\isacharparenleft}{\kern0pt}\isaconst{sri{\isacharunderscore}{\kern0pt}tab{\isachardot}{\kern0pt}sgf{\isacharunderscore}{\kern0pt}gfix}\ \isavar{E}\ \isavar{ar}{\isacharparenright}{\kern0pt}\ {\isacharparenleft}{\kern0pt}{\isasymlambda}{\isacharunderscore}{\kern0pt}\ {\isacharunderscore}{\kern0pt}{\isachardot}{\kern0pt}\ {\isacharbrackleft}{\kern0pt}{\isacharbrackright}{\kern0pt}{\isacharparenright}{\kern0pt}{\isacharparenright}{\kern0pt}\ {\isasymemptyset}\ {\isacharparenleft}{\kern0pt}\isavar{a}\ \isactrlbold {\isasymor}\ \isavar{b}{\isacharparenright}{\kern0pt}{\isasymrbrakk}\ {\isasymLongrightarrow}\ \isaconst{prf{\isacharunderscore}{\kern0pt}derives{\isachardot}{\kern0pt}entails}\ {\isacharparenleft}{\kern0pt}\isaconst{sri{\isacharunderscore}{\kern0pt}host{\isachardot}{\kern0pt}sri{\isacharunderscore}{\kern0pt}derives}\ \isavar{E}\ \isavar{ar}\ \isavar{ante}\ {\isacharparenleft}{\kern0pt}\isaconst{sri{\isacharunderscore}{\kern0pt}tab{\isachardot}{\kern0pt}sgf{\isacharunderscore}{\kern0pt}gfix}\ \isavar{E}\ \isavar{ar}{\isacharparenright}{\kern0pt}\ {\isacharparenleft}{\kern0pt}{\isasymlambda}{\isacharunderscore}{\kern0pt}\ {\isacharunderscore}{\kern0pt}{\isachardot}{\kern0pt}\ {\isacharbrackleft}{\kern0pt}{\isacharbrackright}{\kern0pt}{\isacharparenright}{\kern0pt}{\isacharparenright}{\kern0pt}\ {\isasymemptyset}\ \isavar{a}\ {\isasymor}\ \isaconst{prf{\isacharunderscore}{\kern0pt}derives{\isachardot}{\kern0pt}entails}\ {\isacharparenleft}{\kern0pt}\isaconst{sri{\isacharunderscore}{\kern0pt}host{\isachardot}{\kern0pt}sri{\isacharunderscore}{\kern0pt}derives}\ \isavar{E}\ \isavar{ar}\ \isavar{ante}\ {\isacharparenleft}{\kern0pt}\isaconst{sri{\isacharunderscore}{\kern0pt}tab{\isachardot}{\kern0pt}sgf{\isacharunderscore}{\kern0pt}gfix}\ \isavar{E}\ \isavar{ar}{\isacharparenright}{\kern0pt}\ {\isacharparenleft}{\kern0pt}{\isasymlambda}{\isacharunderscore}{\kern0pt}\ {\isacharunderscore}{\kern0pt}{\isachardot}{\kern0pt}\ {\isacharbrackleft}{\kern0pt}{\isacharbrackright}{\kern0pt}{\isacharparenright}{\kern0pt}{\isacharparenright}{\kern0pt}\ {\isasymemptyset}\ \isavar{b}}%
}%
\SNIP{SIGA-Paper-Statements:thm:sgf-not-all-witness+1-0}{%
\isakeywordONE{thm}\isamarkupfalse%
\ sgf{\isacharunderscore}{\kern0pt}not{\isacharunderscore}{\kern0pt}all{\isacharunderscore}{\kern0pt}witness%
\isanewline%
}%
\SNIP{SIGA-Paper-Statements:thm:sgf-not-all-witness+1-1}{%
\isa{{\isasymlbrakk}\isaconst{sgf{\isacharunderscore}{\kern0pt}hostv}\ \isavar{slt}\ \isavar{sR}\ \isavar{E}\ \isavar{ar}\ \isavar{lv}\ \isavar{ante}{\isacharsemicolon}{\kern0pt}\ \isaconst{prf{\isacharunderscore}{\kern0pt}derives{\isachardot}{\kern0pt}entails}\ {\isacharparenleft}{\kern0pt}\isaconst{sri{\isacharunderscore}{\kern0pt}host{\isachardot}{\kern0pt}sri{\isacharunderscore}{\kern0pt}derives}\ \isavar{E}\ \isavar{ar}\ \isavar{ante}\ {\isacharparenleft}{\kern0pt}\isaconst{sri{\isacharunderscore}{\kern0pt}tab{\isachardot}{\kern0pt}sgf{\isacharunderscore}{\kern0pt}gfix}\ \isavar{E}\ \isavar{ar}{\isacharparenright}{\kern0pt}\ {\isacharparenleft}{\kern0pt}{\isasymlambda}{\isacharunderscore}{\kern0pt}\ {\isacharunderscore}{\kern0pt}{\isachardot}{\kern0pt}\ {\isacharbrackleft}{\kern0pt}{\isacharbrackright}{\kern0pt}{\isacharparenright}{\kern0pt}{\isacharparenright}{\kern0pt}\ {\isasymemptyset}\ {\isacharparenleft}{\kern0pt}\isactrlbold {\isasymnot}\isactrlbold A\ \isactrlbold {\isasymcdot}\ \isavar{u}{\isacharparenright}{\kern0pt}{\isasymrbrakk}\ {\isasymLongrightarrow}\ {\isasymexists}\isabound{n}{\isachardot}{\kern0pt}\ \isaconst{prf{\isacharunderscore}{\kern0pt}derives{\isachardot}{\kern0pt}entails}\ {\isacharparenleft}{\kern0pt}\isaconst{sri{\isacharunderscore}{\kern0pt}host{\isachardot}{\kern0pt}sri{\isacharunderscore}{\kern0pt}derives}\ \isavar{E}\ \isavar{ar}\ \isavar{ante}\ {\isacharparenleft}{\kern0pt}\isaconst{sri{\isacharunderscore}{\kern0pt}tab{\isachardot}{\kern0pt}sgf{\isacharunderscore}{\kern0pt}gfix}\ \isavar{E}\ \isavar{ar}{\isacharparenright}{\kern0pt}\ {\isacharparenleft}{\kern0pt}{\isasymlambda}{\isacharunderscore}{\kern0pt}\ {\isacharunderscore}{\kern0pt}{\isachardot}{\kern0pt}\ {\isacharbrackleft}{\kern0pt}{\isacharbrackright}{\kern0pt}{\isacharparenright}{\kern0pt}{\isacharparenright}{\kern0pt}\ {\isasymemptyset}\ {\isacharparenleft}{\kern0pt}\isactrlbold {\isasymnot}\isavar{u}\ \isactrlbold {\isasymcdot}\ {\isacharparenleft}{\kern0pt}\isactrlbold n\isabound{n}{\isacharparenright}{\kern0pt}{\isacharparenright}{\kern0pt}}%
}%
\SNIP{SIGA-Paper-Statements:thm:sgf-ri-iff+1-0}{%
\isakeywordONE{thm}\isamarkupfalse%
\ sgf{\isacharunderscore}{\kern0pt}ri{\isacharunderscore}{\kern0pt}iff%
\isanewline%
}%
\SNIP{SIGA-Paper-Statements:thm:sgf-ri-iff+1-1}{%
\isa{{\isasymlbrakk}\isaconst{sgf{\isacharunderscore}{\kern0pt}hostv}\ \isavar{slt}\ \isavar{sR}\ \isavar{E}\ \isavar{ar}\ \isavar{lv}\ \isavar{ante}{\isacharsemicolon}{\kern0pt}\ \isavar{k}\ {\isasymin}\ \isavar{E}{\isacharsemicolon}{\kern0pt}\ \isaconst{length}\ \isavar{ns}\ {\isacharequal}{\kern0pt}\ \isavar{ar}\ \isavar{k}{\isasymrbrakk}\ {\isasymLongrightarrow}\ \isaconst{prf{\isacharunderscore}{\kern0pt}derives{\isachardot}{\kern0pt}entails}\ {\isacharparenleft}{\kern0pt}\isaconst{sri{\isacharunderscore}{\kern0pt}host{\isachardot}{\kern0pt}sri{\isacharunderscore}{\kern0pt}derives}\ \isavar{E}\ \isavar{ar}\ \isavar{ante}\ {\isacharparenleft}{\kern0pt}\isaconst{sri{\isacharunderscore}{\kern0pt}tab{\isachardot}{\kern0pt}sgf{\isacharunderscore}{\kern0pt}gfix}\ \isavar{E}\ \isavar{ar}{\isacharparenright}{\kern0pt}\ {\isacharparenleft}{\kern0pt}{\isasymlambda}{\isacharunderscore}{\kern0pt}\ {\isacharunderscore}{\kern0pt}{\isachardot}{\kern0pt}\ {\isacharbrackleft}{\kern0pt}{\isacharbrackright}{\kern0pt}{\isacharparenright}{\kern0pt}{\isacharparenright}{\kern0pt}\ {\isasymemptyset}\ {\isacharparenleft}{\kern0pt}\isaconst{sri{\isacharunderscore}{\kern0pt}F}\ \isavar{k}\ {\isacharparenleft}{\kern0pt}\isaconst{map}\ \isaconst{trm{\isacharunderscore}{\kern0pt}num}\ \isavar{ns}{\isacharparenright}{\kern0pt}\ \isavar{b}{\isacharparenright}{\kern0pt}\ {\isacharequal}{\kern0pt}\ \isaconst{prf{\isacharunderscore}{\kern0pt}derives{\isachardot}{\kern0pt}entails}\ {\isacharparenleft}{\kern0pt}\isaconst{sri{\isacharunderscore}{\kern0pt}host{\isachardot}{\kern0pt}sri{\isacharunderscore}{\kern0pt}derives}\ \isavar{E}\ \isavar{ar}\ \isavar{ante}\ {\isacharparenleft}{\kern0pt}\isaconst{sri{\isacharunderscore}{\kern0pt}tab{\isachardot}{\kern0pt}sgf{\isacharunderscore}{\kern0pt}gfix}\ \isavar{E}\ \isavar{ar}{\isacharparenright}{\kern0pt}\ {\isacharparenleft}{\kern0pt}{\isasymlambda}{\isacharunderscore}{\kern0pt}\ {\isacharunderscore}{\kern0pt}{\isachardot}{\kern0pt}\ {\isacharbrackleft}{\kern0pt}{\isacharbrackright}{\kern0pt}{\isacharparenright}{\kern0pt}{\isacharparenright}{\kern0pt}\ {\isacharbraceleft}{\kern0pt}{\isacharbar}{\kern0pt}\isavar{ante}\ \isavar{k}\ {\isacharparenleft}{\kern0pt}\isaconst{map}\ \isaconst{trm{\isacharunderscore}{\kern0pt}num}\ \isavar{ns}{\isacharparenright}{\kern0pt}{\isacharbar}{\kern0pt}{\isacharbraceright}{\kern0pt}\ \isavar{b}}%
}%
\SNIP{SIGA-Paper-Statements:context:sri-host0+1-0}{%
\isakeywordONE{context}\isamarkupfalse%
\ sri{\isacharunderscore}{\kern0pt}host{\isadigit{0}}%
}%
\SNIP{SIGA-Paper-Statements:thm:sri-complete-open+1-0}{%
\isakeywordONE{thm}\isamarkupfalse%
\ sri{\isacharunderscore}{\kern0pt}complete{\isacharunderscore}{\kern0pt}open%
\isanewline%
}%
\SNIP{SIGA-Paper-Statements:thm:sri-complete-open+1-1}{%
\isa{{\isasymlbrakk}\isaconst{sri{\isacharunderscore}{\kern0pt}host{\isadigit{0}}}\ \isavar{slt}\ \isavar{sR}\ \isavar{E}\ \isavar{ar}\ \isavar{lv}\ \isavar{ante}\ \isavar{X}{\isacharsemicolon}{\kern0pt}\ \isaconst{wftx}\ \isavar{E}\ \isavar{c}{\isacharsemicolon}{\kern0pt}\ \isaconst{sri{\isacharunderscore}{\kern0pt}host{\isachardot}{\kern0pt}rko}\ \isavar{E}\ \isavar{ar}\ \isavar{lv}\ \isavar{ante}\ \isavar{X}\ {\isacharparenleft}{\kern0pt}{\isasymlambda}{\isacharunderscore}{\kern0pt}\ {\isacharunderscore}{\kern0pt}{\isachardot}{\kern0pt}\ {\isacharbrackleft}{\kern0pt}{\isacharbrackright}{\kern0pt}{\isacharparenright}{\kern0pt}\ \isavar{L}\ \isavar{Kp}\ \isavar{s}\ \isavar{c}\ {\isasymlbrace}\isaconst{True}{\isasymrbrace}{\isasymrbrakk}\ {\isasymLongrightarrow}\ \isaconst{prf{\isacharunderscore}{\kern0pt}derives{\isachardot}{\kern0pt}entails}\ {\isacharparenleft}{\kern0pt}\isaconst{sri{\isacharunderscore}{\kern0pt}host{\isachardot}{\kern0pt}sri{\isacharunderscore}{\kern0pt}derives}\ \isavar{E}\ \isavar{ar}\ \isavar{ante}\ \isavar{X}\ {\isacharparenleft}{\kern0pt}{\isasymlambda}{\isacharunderscore}{\kern0pt}\ {\isacharunderscore}{\kern0pt}{\isachardot}{\kern0pt}\ {\isacharbrackleft}{\kern0pt}{\isacharbrackright}{\kern0pt}{\isacharparenright}{\kern0pt}{\isacharparenright}{\kern0pt}\ {\isasymemptyset}\ \isavar{c}}%
}%
\SNIP{SIGA-Paper-Statements:context:sri-hostv0+1-0}{%
\isakeywordONE{context}\isamarkupfalse%
\ sri{\isacharunderscore}{\kern0pt}hostv{\isadigit{0}}%
}%
\SNIP{SIGA-Paper-Statements:thm:sri-sound-iff-truths+1-0}{%
\isakeywordONE{thm}\isamarkupfalse%
\ sri{\isacharunderscore}{\kern0pt}sound{\isacharunderscore}{\kern0pt}iff{\isacharunderscore}{\kern0pt}truths%
\isanewline%
}%
\SNIP{SIGA-Paper-Statements:thm:sri-sound-iff-truths+1-1}{%
\isa{\isaconst{sri{\isacharunderscore}{\kern0pt}hostv{\isadigit{0}}}\ \isavar{slt}\ \isavar{sR}\ \isavar{E}\ \isavar{ar}\ \isavar{lv}\ \isavar{ante}\ \isavar{X}\ {\isasymLongrightarrow}\ \isaconst{sri{\isacharunderscore}{\kern0pt}sound}\ \isavar{slt}\ \isavar{sR}\ \isavar{E}\ \isavar{ar}\ \isavar{lv}\ \isavar{ante}\ \isavar{X}\ {\isacharequal}{\kern0pt}\ {\isacharparenleft}{\kern0pt}{\isasymforall}\isabound{c}{\isachardot}{\kern0pt}\ \isaconst{wftx}\ \isavar{E}\ \isabound{c}\ {\isasymlongrightarrow}\ \isaconst{prf{\isacharunderscore}{\kern0pt}derives{\isachardot}{\kern0pt}entails}\ {\isacharparenleft}{\kern0pt}\isaconst{sri{\isacharunderscore}{\kern0pt}host{\isachardot}{\kern0pt}sri{\isacharunderscore}{\kern0pt}derives}\ \isavar{E}\ \isavar{ar}\ \isavar{ante}\ \isavar{X}\ {\isacharparenleft}{\kern0pt}{\isasymlambda}{\isacharunderscore}{\kern0pt}\ {\isacharunderscore}{\kern0pt}{\isachardot}{\kern0pt}\ {\isacharbrackleft}{\kern0pt}{\isacharbrackright}{\kern0pt}{\isacharparenright}{\kern0pt}{\isacharparenright}{\kern0pt}\ {\isasymemptyset}\ \isabound{c}\ {\isacharequal}{\kern0pt}\ {\isacharparenleft}{\kern0pt}{\isasymexists}\isabound{s}{\isachardot}{\kern0pt}\ \isaconst{sri{\isacharunderscore}{\kern0pt}host{\isachardot}{\kern0pt}rko}\ \isavar{E}\ \isavar{ar}\ \isavar{lv}\ \isavar{ante}\ \isavar{X}\ {\isacharparenleft}{\kern0pt}{\isasymlambda}{\isacharunderscore}{\kern0pt}\ {\isacharunderscore}{\kern0pt}{\isachardot}{\kern0pt}\ {\isacharbrackleft}{\kern0pt}{\isacharbrackright}{\kern0pt}{\isacharparenright}{\kern0pt}\ {\isacharparenleft}{\kern0pt}\isaconst{sri{\isacharunderscore}{\kern0pt}host{\isachardot}{\kern0pt}sri{\isacharunderscore}{\kern0pt}L}\ \isavar{slt}\ \isavar{E}\ \isavar{ar}\ \isavar{lv}\ \isavar{ante}\ \isavar{X}\ {\isacharparenleft}{\kern0pt}{\isasymlambda}{\isacharunderscore}{\kern0pt}\ {\isacharunderscore}{\kern0pt}{\isachardot}{\kern0pt}\ {\isacharbrackleft}{\kern0pt}{\isacharbrackright}{\kern0pt}{\isacharparenright}{\kern0pt}{\isacharparenright}{\kern0pt}\ {\isacharparenleft}{\kern0pt}{\isasymlambda}{\isacharunderscore}{\kern0pt}{\isachardot}{\kern0pt}\ \isaconst{True}{\isacharparenright}{\kern0pt}\ \isabound{s}\ \isabound{c}\ {\isasymlbrace}\isaconst{True}{\isasymrbrace}{\isacharparenright}{\kern0pt}{\isacharparenright}{\kern0pt}}%
}%
\SNIP{SIGA-Paper-Statements:context:sri-tab-re+2-0}{%
\isakeywordONE{context}\isamarkupfalse%
\ sri{\isacharunderscore}{\kern0pt}tab{\isacharunderscore}{\kern0pt}re%
}%
\SNIP{SIGA-Paper-Statements:thm:sgm-gfix-thms-re+1-0}{%
\isakeywordONE{thm}\isamarkupfalse%
\ sgm{\isacharunderscore}{\kern0pt}gfix{\isacharunderscore}{\kern0pt}thms{\isacharunderscore}{\kern0pt}re%
\isanewline%
}%
\SNIP{SIGA-Paper-Statements:thm:sgm-gfix-thms-re+1-1}{%
\isa{\isaconst{sri{\isacharunderscore}{\kern0pt}tab{\isacharunderscore}{\kern0pt}re}\ \isavar{slt}\ \isavar{sR}\ \isavar{E}\ \isavar{ar}\ \isavar{lv}\ \isavar{ante}\ \isavar{arC}\ \isavar{anteC}\ {\isasymLongrightarrow}\ \isaconst{renp}\ {\isacharparenleft}{\kern0pt}{\isasymlambda}\isabound{k}{\isachardot}{\kern0pt}\ \isaconst{prf{\isacharunderscore}{\kern0pt}derives{\isachardot}{\kern0pt}entails}\ {\isacharparenleft}{\kern0pt}\isaconst{sri{\isacharunderscore}{\kern0pt}host{\isachardot}{\kern0pt}sri{\isacharunderscore}{\kern0pt}derives}\ \isavar{E}\ \isavar{ar}\ \isavar{ante}\ {\isacharparenleft}{\kern0pt}\isaconst{sri{\isacharunderscore}{\kern0pt}tab{\isachardot}{\kern0pt}sgf{\isacharunderscore}{\kern0pt}gfix}\ \isavar{E}\ \isavar{ar}{\isacharparenright}{\kern0pt}\ {\isacharparenleft}{\kern0pt}{\isasymlambda}{\isacharunderscore}{\kern0pt}\ {\isacharunderscore}{\kern0pt}{\isachardot}{\kern0pt}\ {\isacharbrackleft}{\kern0pt}{\isacharbrackright}{\kern0pt}{\isacharparenright}{\kern0pt}{\isacharparenright}{\kern0pt}\ {\isasymemptyset}\ {\isacharparenleft}{\kern0pt}\isaconst{decode}\ \isabound{k}{\isacharparenright}{\kern0pt}{\isacharparenright}{\kern0pt}}%
}%
\SNIP{SIGA-Paper-Statements:thm:hg2-goedel2-fin+1-0}{%
\isakeywordONE{thm}\isamarkupfalse%
\ hg{\isadigit{2}}{\isacharunderscore}{\kern0pt}goedel{\isadigit{2}}{\isacharunderscore}{\kern0pt}fin%
\isanewline%
}%
\SNIP{SIGA-Paper-Statements:thm:hg2-goedel2-fin+1-1}{%
\isa{{\isasymlbrakk}\isaconst{sri{\isacharunderscore}{\kern0pt}tab{\isacharunderscore}{\kern0pt}re}\ \isavar{slt}\ \isavar{sR}\ \isavar{E}\ \isavar{ar}\ \isavar{lv}\ \isavar{ante}\ \isavar{arC}\ \isavar{anteC}{\isacharsemicolon}{\kern0pt}\ \isaconst{set}\ \isavar{ks}\ {\isacharequal}{\kern0pt}\ \isavar{E}{\isacharsemicolon}{\kern0pt}\ \isaconst{sri{\isacharunderscore}{\kern0pt}ordv}\ \isavar{slt}\ \isavar{sR}{\isasymrbrakk}\ {\isasymLongrightarrow}\ {\isasymnot}\ \isaconst{prf{\isacharunderscore}{\kern0pt}derives{\isachardot}{\kern0pt}entails}\ {\isacharparenleft}{\kern0pt}\isaconst{sri{\isacharunderscore}{\kern0pt}host{\isachardot}{\kern0pt}sri{\isacharunderscore}{\kern0pt}derives}\ \isavar{E}\ \isavar{ar}\ \isavar{ante}\ {\isacharparenleft}{\kern0pt}\isaconst{sri{\isacharunderscore}{\kern0pt}tab{\isachardot}{\kern0pt}sgf{\isacharunderscore}{\kern0pt}gfix}\ \isavar{E}\ \isavar{ar}{\isacharparenright}{\kern0pt}\ {\isacharparenleft}{\kern0pt}{\isasymlambda}{\isacharunderscore}{\kern0pt}\ {\isacharunderscore}{\kern0pt}{\isachardot}{\kern0pt}\ {\isacharbrackleft}{\kern0pt}{\isacharbrackright}{\kern0pt}{\isacharparenright}{\kern0pt}{\isacharparenright}{\kern0pt}\ {\isasymemptyset}\ {\isacharparenleft}{\kern0pt}\isactrlbold A\ \isactrlbold {\isasymcdot}\ {\isacharparenleft}{\kern0pt}\isactrlbold {\isasymlambda}{\isacharparenleft}{\kern0pt}\isactrlbold {\isasymnot}\isaconst{iChkD}\ {\isacharparenleft}{\kern0pt}\isaconst{drvChkIdxG}\ {\isacharparenleft}{\kern0pt}\isaconst{hostL}\ {\isacharparenleft}{\kern0pt}\isaconst{finMemIdx}\ \isavar{ks}{\isacharparenright}{\kern0pt}\ {\isacharparenleft}{\kern0pt}\isaconst{finTabIdx}\ \isavar{ks}\ \isavar{ar}{\isacharparenright}{\kern0pt}\ {\isacharparenleft}{\kern0pt}\isaconst{finTabIdx}\ \isavar{ks}\ {\isacharparenleft}{\kern0pt}{\isasymlambda}\isabound{k}{\isachardot}{\kern0pt}\ {\isasymlbrace}\isavar{ante}\ \isabound{k}\ {\isacharparenleft}{\kern0pt}\isaconst{map}\ \isaconst{trmVar}\ {\isacharbrackleft}{\kern0pt}{\isadigit{0}}{\isachardot}{\kern0pt}{\isachardot}{\kern0pt}{\isacharless}{\kern0pt}\isavar{ar}\ \isabound{k}{\isacharbrackright}{\kern0pt}{\isacharparenright}{\kern0pt}{\isasymrbrace}{\isacharparenright}{\kern0pt}{\isacharparenright}{\kern0pt}\ {\isacharparenleft}{\kern0pt}\isaconst{hostLx}\ {\isacharparenleft}{\kern0pt}\isaconst{finMemIdx}\ \isavar{ks}{\isacharparenright}{\kern0pt}\ {\isacharparenleft}{\kern0pt}\isaconst{chkGfixXIdx}\ {\isacharparenleft}{\kern0pt}\isaconst{miG}\ {\isacharparenleft}{\kern0pt}\isaconst{finMemIdx}\ \isavar{ks}{\isacharparenright}{\kern0pt}{\isacharparenright}{\kern0pt}\ {\isacharparenleft}{\kern0pt}\isaconst{finTabIdx}\ \isavar{ks}\ \isavar{ar}{\isacharparenright}{\kern0pt}\ {\isacharparenleft}{\kern0pt}\isaconst{wftXdIdx}\ {\isacharparenleft}{\kern0pt}\isaconst{miG}\ {\isacharparenleft}{\kern0pt}\isaconst{finMemIdx}\ \isavar{ks}{\isacharparenright}{\kern0pt}{\isacharparenright}{\kern0pt}{\isacharparenright}{\kern0pt}{\isacharparenright}{\kern0pt}{\isacharparenright}{\kern0pt}{\isacharparenright}{\kern0pt}{\isacharparenright}{\kern0pt}\ \isactrlbold v\isactrlsub {\isadigit{0}}\ \isaconst{cEq{\isadigit{0}}{\isadigit{1}}}{\isacharparenright}{\kern0pt}{\isacharparenright}{\kern0pt}{\isacharparenright}{\kern0pt}}%
}%
\SNIP{SIGA-Paper-Statements:thm:c3x-hostLg-faithful-fin+1-0}{%
\isakeywordONE{thm}\isamarkupfalse%
\ c{\isadigit{3}}x{\isacharunderscore}{\kern0pt}hostLg{\isacharunderscore}{\kern0pt}faithful{\isacharunderscore}{\kern0pt}fin%
\isanewline%
}%
\SNIP{SIGA-Paper-Statements:thm:c3x-hostLg-faithful-fin+1-1}{%
\isa{{\isasymlbrakk}\isaconst{sri{\isacharunderscore}{\kern0pt}tab{\isacharunderscore}{\kern0pt}re}\ \isavar{slt}\ \isavar{sR}\ \isavar{E}\ \isavar{ar}\ \isavar{lv}\ \isavar{ante}\ \isavar{arC}\ \isavar{anteC}{\isacharsemicolon}{\kern0pt}\ \isaconst{set}\ \isavar{ks}\ {\isacharequal}{\kern0pt}\ \isavar{E}{\isasymrbrakk}\ {\isasymLongrightarrow}\ {\isacharparenleft}{\kern0pt}{\isasymemptyset}\ {\isasymturnstile}\ \isaconst{iChkD}\ {\isacharparenleft}{\kern0pt}\isaconst{drvChkIdxG}\ {\isacharparenleft}{\kern0pt}\isaconst{hostL}\ {\isacharparenleft}{\kern0pt}\isaconst{finMemIdx}\ \isavar{ks}{\isacharparenright}{\kern0pt}\ {\isacharparenleft}{\kern0pt}\isaconst{finTabIdx}\ \isavar{ks}\ \isavar{ar}{\isacharparenright}{\kern0pt}\ {\isacharparenleft}{\kern0pt}\isaconst{finTabIdx}\ \isavar{ks}\ {\isacharparenleft}{\kern0pt}{\isasymlambda}\isabound{k}{\isachardot}{\kern0pt}\ {\isasymlbrace}\isavar{ante}\ \isabound{k}\ {\isacharparenleft}{\kern0pt}\isaconst{map}\ \isaconst{trmVar}\ {\isacharbrackleft}{\kern0pt}{\isadigit{0}}{\isachardot}{\kern0pt}{\isachardot}{\kern0pt}{\isacharless}{\kern0pt}\isavar{ar}\ \isabound{k}{\isacharbrackright}{\kern0pt}{\isacharparenright}{\kern0pt}{\isasymrbrace}{\isacharparenright}{\kern0pt}{\isacharparenright}{\kern0pt}\ {\isacharparenleft}{\kern0pt}\isaconst{hostLx}\ {\isacharparenleft}{\kern0pt}\isaconst{finMemIdx}\ \isavar{ks}{\isacharparenright}{\kern0pt}\ {\isacharparenleft}{\kern0pt}\isaconst{chkGfixXIdx}\ {\isacharparenleft}{\kern0pt}\isaconst{miG}\ {\isacharparenleft}{\kern0pt}\isaconst{finMemIdx}\ \isavar{ks}{\isacharparenright}{\kern0pt}{\isacharparenright}{\kern0pt}\ {\isacharparenleft}{\kern0pt}\isaconst{finTabIdx}\ \isavar{ks}\ \isavar{ar}{\isacharparenright}{\kern0pt}\ {\isacharparenleft}{\kern0pt}\isaconst{wftXdIdx}\ {\isacharparenleft}{\kern0pt}\isaconst{miG}\ {\isacharparenleft}{\kern0pt}\isaconst{finMemIdx}\ \isavar{ks}{\isacharparenright}{\kern0pt}{\isacharparenright}{\kern0pt}{\isacharparenright}{\kern0pt}{\isacharparenright}{\kern0pt}{\isacharparenright}{\kern0pt}{\isacharparenright}{\kern0pt}{\isacharparenright}{\kern0pt}\ {\isacharparenleft}{\kern0pt}\isactrlbold n{\isasymlbrace}\isavar{P}{\isasymrbrace}{\isacharparenright}{\kern0pt}\ {\isacharparenleft}{\kern0pt}\isactrlbold n{\isasymlbrace}\isavar{c}{\isasymrbrace}{\isacharparenright}{\kern0pt}{\isacharparenright}{\kern0pt}\ {\isacharequal}{\kern0pt}\ \isaconst{prf{\isacharunderscore}{\kern0pt}derives{\isachardot}{\kern0pt}proves}\ {\isacharparenleft}{\kern0pt}\isaconst{sri{\isacharunderscore}{\kern0pt}host{\isachardot}{\kern0pt}sri{\isacharunderscore}{\kern0pt}derives}\ \isavar{E}\ \isavar{ar}\ \isavar{ante}\ {\isacharparenleft}{\kern0pt}\isaconst{sri{\isacharunderscore}{\kern0pt}tab{\isachardot}{\kern0pt}sgf{\isacharunderscore}{\kern0pt}gfix}\ \isavar{E}\ \isavar{ar}{\isacharparenright}{\kern0pt}\ {\isacharparenleft}{\kern0pt}{\isasymlambda}{\isacharunderscore}{\kern0pt}\ {\isacharunderscore}{\kern0pt}{\isachardot}{\kern0pt}\ {\isacharbrackleft}{\kern0pt}{\isacharbrackright}{\kern0pt}{\isacharparenright}{\kern0pt}{\isacharparenright}{\kern0pt}\ \isavar{P}\ {\isasymemptyset}\ \isavar{c}}%
}%
\SNIP{SIGA-Paper-Statements:context:sri-tab-rev+1-0}{%
\isakeywordONE{context}\isamarkupfalse%
\ sri{\isacharunderscore}{\kern0pt}tab{\isacharunderscore}{\kern0pt}rev%
}%
\SNIP{SIGA-Paper-Statements:thm:sgm-gfix-pg+1-0}{%
\isakeywordONE{thm}\isamarkupfalse%
\ sgm{\isacharunderscore}{\kern0pt}gfix{\isacharunderscore}{\kern0pt}pg%
\isanewline%
}%
\SNIP{SIGA-Paper-Statements:thm:sgm-gfix-pg+1-1}{%
\isa{\isaconst{sri{\isacharunderscore}{\kern0pt}tab{\isacharunderscore}{\kern0pt}rev}\ \isavar{slt}\ \isavar{sR}\ \isavar{E}\ \isavar{ar}\ \isavar{lv}\ \isavar{ante}\ \isavar{arC}\ \isavar{anteC}\ {\isasymLongrightarrow}\ \isaconst{sgm{\isacharunderscore}{\kern0pt}pg}\ \isavar{slt}\ \isavar{sR}\ \isavar{E}\ \isavar{ar}\ \isavar{lv}\ \isavar{ante}\ {\isacharparenleft}{\kern0pt}\isaconst{sri{\isacharunderscore}{\kern0pt}tab{\isachardot}{\kern0pt}sgf{\isacharunderscore}{\kern0pt}gfix}\ \isavar{E}\ \isavar{ar}{\isacharparenright}{\kern0pt}}%
}%
\SNIP{SIGA-Paper-Statements:thm:sgm-gfix-no-biv+1-0}{%
\isakeywordONE{thm}\isamarkupfalse%
\ sgm{\isacharunderscore}{\kern0pt}gfix{\isacharunderscore}{\kern0pt}no{\isacharunderscore}{\kern0pt}biv%
\isanewline%
}%
\SNIP{SIGA-Paper-Statements:thm:sgm-gfix-no-biv+1-1}{%
\isa{\isaconst{sri{\isacharunderscore}{\kern0pt}tab{\isacharunderscore}{\kern0pt}rev}\ \isavar{slt}\ \isavar{sR}\ \isavar{E}\ \isavar{ar}\ \isavar{lv}\ \isavar{ante}\ \isavar{arC}\ \isavar{anteC}\ {\isasymLongrightarrow}\ {\isasymexists}\isabound{x}{\isachardot}{\kern0pt}\ \isabound{x}\ {\isasymin}\ {\isacharminus}{\kern0pt}\ \isaconst{diagK}\ {\isasymand}\ {\isasymnot}\ \isaconst{prf{\isacharunderscore}{\kern0pt}derives{\isachardot}{\kern0pt}entails}\ {\isacharparenleft}{\kern0pt}\isaconst{sri{\isacharunderscore}{\kern0pt}host{\isachardot}{\kern0pt}sri{\isacharunderscore}{\kern0pt}derives}\ \isavar{E}\ \isavar{ar}\ \isavar{ante}\ {\isacharparenleft}{\kern0pt}\isaconst{sri{\isacharunderscore}{\kern0pt}tab{\isachardot}{\kern0pt}sgf{\isacharunderscore}{\kern0pt}gfix}\ \isavar{E}\ \isavar{ar}{\isacharparenright}{\kern0pt}\ {\isacharparenleft}{\kern0pt}{\isasymlambda}{\isacharunderscore}{\kern0pt}\ {\isacharunderscore}{\kern0pt}{\isachardot}{\kern0pt}\ {\isacharbrackleft}{\kern0pt}{\isacharbrackright}{\kern0pt}{\isacharparenright}{\kern0pt}{\isacharparenright}{\kern0pt}\ {\isasymemptyset}\ {\isacharparenleft}{\kern0pt}\isactrlbold A\ \isactrlbold {\isasymcdot}\ \isaconst{ofam}\ \isabound{x}\ \isactrlbold B{\isacharparenright}{\kern0pt}}%
}%
\SNIP{SIGA-Paper-Statements:thm:sgm-gfix-halting-undecided+1-0}{%
\isakeywordONE{thm}\isamarkupfalse%
\ sgm{\isacharunderscore}{\kern0pt}gfix{\isacharunderscore}{\kern0pt}halting{\isacharunderscore}{\kern0pt}undecided%
\isanewline%
}%
\SNIP{SIGA-Paper-Statements:thm:sgm-gfix-halting-undecided+1-1}{%
\isa{\isaconst{sri{\isacharunderscore}{\kern0pt}tab{\isacharunderscore}{\kern0pt}rev}\ \isavar{slt}\ \isavar{sR}\ \isavar{E}\ \isavar{ar}\ \isavar{lv}\ \isavar{ante}\ \isavar{arC}\ \isavar{anteC}\ {\isasymLongrightarrow}\ {\isasymexists}\isabound{x}{\isachardot}{\kern0pt}\ \isabound{x}\ {\isasymin}\ {\isacharminus}{\kern0pt}\ \isaconst{diagK}\ {\isasymand}\ {\isasymnot}\ \isaconst{prf{\isacharunderscore}{\kern0pt}derives{\isachardot}{\kern0pt}entails}\ {\isacharparenleft}{\kern0pt}\isaconst{sri{\isacharunderscore}{\kern0pt}host{\isachardot}{\kern0pt}sri{\isacharunderscore}{\kern0pt}derives}\ \isavar{E}\ \isavar{ar}\ \isavar{ante}\ {\isacharparenleft}{\kern0pt}\isaconst{sri{\isacharunderscore}{\kern0pt}tab{\isachardot}{\kern0pt}sgf{\isacharunderscore}{\kern0pt}gfix}\ \isavar{E}\ \isavar{ar}{\isacharparenright}{\kern0pt}\ {\isacharparenleft}{\kern0pt}{\isasymlambda}{\isacharunderscore}{\kern0pt}\ {\isacharunderscore}{\kern0pt}{\isachardot}{\kern0pt}\ {\isacharbrackleft}{\kern0pt}{\isacharbrackright}{\kern0pt}{\isacharparenright}{\kern0pt}{\isacharparenright}{\kern0pt}\ {\isasymemptyset}\ {\isacharparenleft}{\kern0pt}\isactrlbold A\ \isactrlbold {\isasymcdot}\ \isaconst{ofam}\ \isabound{x}{\isacharparenright}{\kern0pt}\ {\isasymand}\ {\isasymnot}\ \isaconst{prf{\isacharunderscore}{\kern0pt}derives{\isachardot}{\kern0pt}entails}\ {\isacharparenleft}{\kern0pt}\isaconst{sri{\isacharunderscore}{\kern0pt}host{\isachardot}{\kern0pt}sri{\isacharunderscore}{\kern0pt}derives}\ \isavar{E}\ \isavar{ar}\ \isavar{ante}\ {\isacharparenleft}{\kern0pt}\isaconst{sri{\isacharunderscore}{\kern0pt}tab{\isachardot}{\kern0pt}sgf{\isacharunderscore}{\kern0pt}gfix}\ \isavar{E}\ \isavar{ar}{\isacharparenright}{\kern0pt}\ {\isacharparenleft}{\kern0pt}{\isasymlambda}{\isacharunderscore}{\kern0pt}\ {\isacharunderscore}{\kern0pt}{\isachardot}{\kern0pt}\ {\isacharbrackleft}{\kern0pt}{\isacharbrackright}{\kern0pt}{\isacharparenright}{\kern0pt}{\isacharparenright}{\kern0pt}\ {\isasymemptyset}\ {\isacharparenleft}{\kern0pt}\isactrlbold {\isasymnot}\isactrlbold A\ \isactrlbold {\isasymcdot}\ \isaconst{ofam}\ \isabound{x}{\isacharparenright}{\kern0pt}}%
}%
\SNIP{SIGA-Paper-Statements:context:sgv-exG+1-0}{%
\isakeywordONE{context}\isamarkupfalse%
\ sgv{\isacharunderscore}{\kern0pt}exG%
}%
\SNIP{SIGA-Paper-Statements:thm:sgv-WF-gamma0+2-0}{%
\isakeywordONE{thm}\isamarkupfalse%
\ sgv{\isacharunderscore}{\kern0pt}WF{\isacharunderscore}{\kern0pt}gamma{\isadigit{0}}%
\isanewline%
}%
\SNIP{SIGA-Paper-Statements:thm:sgv-WF-gamma0+2-1}{%
\isa{\isaconst{sgv{\isacharunderscore}{\kern0pt}exG}\ \isavar{slt}\ \isavar{sR}\ \isavar{E}\ \isavar{ar}\ \isavar{lv}\ \isavar{ante}\ \isavar{X}\ \isavar{kV}\ {\isasymLongrightarrow}\ \isaconst{prf{\isacharunderscore}{\kern0pt}derives{\isachardot}{\kern0pt}entails}\ {\isacharparenleft}{\kern0pt}\isaconst{sri{\isacharunderscore}{\kern0pt}host{\isachardot}{\kern0pt}sri{\isacharunderscore}{\kern0pt}derives}\ \isavar{E}\ \isavar{ar}\ \isavar{ante}\ \isavar{X}\ {\isacharparenleft}{\kern0pt}{\isasymlambda}{\isacharunderscore}{\kern0pt}\ {\isacharunderscore}{\kern0pt}{\isachardot}{\kern0pt}\ {\isacharbrackleft}{\kern0pt}{\isacharbrackright}{\kern0pt}{\isacharparenright}{\kern0pt}{\isacharparenright}{\kern0pt}\ {\isasymemptyset}\ {\isacharparenleft}{\kern0pt}\isaconst{trmWF}\ \isaconst{trmNatD}\ \isaconst{vOp}{\isacharparenright}{\kern0pt}}%
}%
\SNIP{SIGA-Paper-Statements:context:sgv-ex+1-0}{%
\isakeywordONE{context}\isamarkupfalse%
\ sgv{\isacharunderscore}{\kern0pt}ex%
}%
\SNIP{SIGA-Paper-Statements:thm:sgv-WF-gamma0+3-0}{%
\isakeywordONE{thm}\isamarkupfalse%
\ sgv{\isacharunderscore}{\kern0pt}WF{\isacharunderscore}{\kern0pt}gamma{\isadigit{0}}%
\isanewline%
}%
\SNIP{SIGA-Paper-Statements:thm:sgv-WF-gamma0+3-1}{%
\isa{\isaconst{sgv{\isacharunderscore}{\kern0pt}ex}\ \isavar{slt}\ \isavar{sR}\ \isavar{E}\ \isavar{ar}\ \isavar{lv}\ \isavar{ante}\ \isavar{kV}\ {\isasymLongrightarrow}\ \isaconst{prf{\isacharunderscore}{\kern0pt}derives{\isachardot}{\kern0pt}entails}\ {\isacharparenleft}{\kern0pt}\isaconst{sri{\isacharunderscore}{\kern0pt}host{\isachardot}{\kern0pt}sri{\isacharunderscore}{\kern0pt}derives}\ \isavar{E}\ \isavar{ar}\ \isavar{ante}\ {\isacharparenleft}{\kern0pt}\isaconst{sri{\isacharunderscore}{\kern0pt}tab{\isachardot}{\kern0pt}sgf{\isacharunderscore}{\kern0pt}gfix}\ \isavar{E}\ \isavar{ar}{\isacharparenright}{\kern0pt}\ {\isacharparenleft}{\kern0pt}{\isasymlambda}{\isacharunderscore}{\kern0pt}\ {\isacharunderscore}{\kern0pt}{\isachardot}{\kern0pt}\ {\isacharbrackleft}{\kern0pt}{\isacharbrackright}{\kern0pt}{\isacharparenright}{\kern0pt}{\isacharparenright}{\kern0pt}\ {\isasymemptyset}\ {\isacharparenleft}{\kern0pt}\isaconst{trmWF}\ \isaconst{trmNatD}\ \isaconst{vOp}{\isacharparenright}{\kern0pt}}%
}%
\SNIP{SIGA-Paper-Statements:context:sgb-ex+1-0}{%
\isakeywordONE{context}\isamarkupfalse%
\ sgb{\isacharunderscore}{\kern0pt}ex%
}%
\SNIP{SIGA-Paper-Statements:thm:sgb-WF-bh+1-0}{%
\isakeywordONE{thm}\isamarkupfalse%
\ sgb{\isacharunderscore}{\kern0pt}WF{\isacharunderscore}{\kern0pt}bh%
\isanewline%
}%
\SNIP{SIGA-Paper-Statements:thm:sgb-WF-bh+1-1}{%
\isa{\isaconst{sgb{\isacharunderscore}{\kern0pt}ex}\ \isavar{slt}\ \isavar{sR}\ \isavar{E}\ \isavar{ar}\ \isavar{lv}\ \isavar{ante}\ \isavar{kA}\ \isavar{kR}\ {\isasymLongrightarrow}\ \isaconst{prf{\isacharunderscore}{\kern0pt}derives{\isachardot}{\kern0pt}entails}\ {\isacharparenleft}{\kern0pt}\isaconst{sri{\isacharunderscore}{\kern0pt}host{\isachardot}{\kern0pt}sri{\isacharunderscore}{\kern0pt}derives}\ \isavar{E}\ \isavar{ar}\ \isavar{ante}\ {\isacharparenleft}{\kern0pt}\isaconst{sri{\isacharunderscore}{\kern0pt}tab{\isachardot}{\kern0pt}sgf{\isacharunderscore}{\kern0pt}gfix}\ \isavar{E}\ \isavar{ar}{\isacharparenright}{\kern0pt}\ {\isacharparenleft}{\kern0pt}{\isasymlambda}{\isacharunderscore}{\kern0pt}\ {\isacharunderscore}{\kern0pt}{\isachardot}{\kern0pt}\ {\isacharbrackleft}{\kern0pt}{\isacharbrackright}{\kern0pt}{\isacharparenright}{\kern0pt}{\isacharparenright}{\kern0pt}\ {\isasymemptyset}\ {\isacharparenleft}{\kern0pt}\isaconst{trmWF}\ \isaconst{trmNatD}\ \isaconst{bOpC}{\isacharparenright}{\kern0pt}}%
}%
\SNIP{SIGA-Paper-Statements:context:sgo-ex+2-0}{%
\isakeywordONE{context}\isamarkupfalse%
\ sgo{\isacharunderscore}{\kern0pt}ex%
}%
\SNIP{SIGA-Paper-Statements:thm:sgo-WF-otk+1-0}{%
\isakeywordONE{thm}\isamarkupfalse%
\ sgo{\isacharunderscore}{\kern0pt}WF{\isacharunderscore}{\kern0pt}otk%
\isanewline%
}%
\SNIP{SIGA-Paper-Statements:thm:sgo-WF-otk+1-1}{%
\isa{\isaconst{sgo{\isacharunderscore}{\kern0pt}ex}\ \isavar{slt}\ \isavar{sR}\ \isavar{E}\ \isavar{ar}\ \isavar{lv}\ \isavar{ante}\ \isavar{k}\ \isavar{kR}\ \isavar{kM}\ {\isasymLongrightarrow}\ \isaconst{prf{\isacharunderscore}{\kern0pt}derives{\isachardot}{\kern0pt}entails}\ {\isacharparenleft}{\kern0pt}\isaconst{sri{\isacharunderscore}{\kern0pt}host{\isachardot}{\kern0pt}sri{\isacharunderscore}{\kern0pt}derives}\ \isavar{E}\ \isavar{ar}\ \isavar{ante}\ {\isacharparenleft}{\kern0pt}\isaconst{sri{\isacharunderscore}{\kern0pt}tab{\isachardot}{\kern0pt}sgf{\isacharunderscore}{\kern0pt}gfix}\ \isavar{E}\ \isavar{ar}{\isacharparenright}{\kern0pt}\ {\isacharparenleft}{\kern0pt}{\isasymlambda}{\isacharunderscore}{\kern0pt}\ {\isacharunderscore}{\kern0pt}{\isachardot}{\kern0pt}\ {\isacharbrackleft}{\kern0pt}{\isacharbrackright}{\kern0pt}{\isacharparenright}{\kern0pt}{\isacharparenright}{\kern0pt}\ {\isasymemptyset}\ {\isacharparenleft}{\kern0pt}\isaconst{trmWF}\ \isaconst{trmNatD}\ {\isacharparenleft}{\kern0pt}\isaconst{oOpCK}\ \isavar{k}{\isacharparenright}{\kern0pt}{\isacharparenright}{\kern0pt}}%
}%
\SNIP{SIGA-Paper-Statements:context:c3-exG+1-0}{%
\isakeywordONE{context}\isamarkupfalse%
\ c{\isadigit{3}}{\isacharunderscore}{\kern0pt}exG%
}%
\SNIP{SIGA-Paper-Statements:thm:c3-ConIGA+2-0}{%
\isakeywordONE{thm}\isamarkupfalse%
\ c{\isadigit{3}}{\isacharunderscore}{\kern0pt}ConIGA%
\isanewline%
}%
\SNIP{SIGA-Paper-Statements:thm:c3-ConIGA+2-1}{%
\isa{\isaconst{c{\isadigit{3}}{\isacharunderscore}{\kern0pt}exG}\ \isavar{slt}\ \isavar{sR}\ \isavar{E}\ \isavar{ar}\ \isavar{lv}\ \isavar{ante}\ \isavar{X}\ \isavar{kU}\ \isavar{kH}\ {\isasymLongrightarrow}\ \isaconst{prf{\isacharunderscore}{\kern0pt}derives{\isachardot}{\kern0pt}entails}\ {\isacharparenleft}{\kern0pt}\isaconst{sri{\isacharunderscore}{\kern0pt}host{\isachardot}{\kern0pt}sri{\isacharunderscore}{\kern0pt}derives}\ \isavar{E}\ \isavar{ar}\ \isavar{ante}\ \isavar{X}\ {\isacharparenleft}{\kern0pt}{\isasymlambda}{\isacharunderscore}{\kern0pt}\ {\isacharunderscore}{\kern0pt}{\isachardot}{\kern0pt}\ {\isacharbrackleft}{\kern0pt}{\isacharbrackright}{\kern0pt}{\isacharparenright}{\kern0pt}{\isacharparenright}{\kern0pt}\ {\isasymemptyset}\ \isaconst{ConIGA}}%
}%
\SNIP{SIGA-Paper-Statements:context:c3-ex+1-0}{%
\isakeywordONE{context}\isamarkupfalse%
\ c{\isadigit{3}}{\isacharunderscore}{\kern0pt}ex%
}%
\SNIP{SIGA-Paper-Statements:thm:c3-ConIGA+3-0}{%
\isakeywordONE{thm}\isamarkupfalse%
\ c{\isadigit{3}}{\isacharunderscore}{\kern0pt}ConIGA%
\isanewline%
}%
\SNIP{SIGA-Paper-Statements:thm:c3-ConIGA+3-1}{%
\isa{\isaconst{c{\isadigit{3}}{\isacharunderscore}{\kern0pt}ex}\ \isavar{slt}\ \isavar{sR}\ \isavar{E}\ \isavar{ar}\ \isavar{lv}\ \isavar{ante}\ \isavar{kU}\ \isavar{kH}\ {\isasymLongrightarrow}\ \isaconst{prf{\isacharunderscore}{\kern0pt}derives{\isachardot}{\kern0pt}entails}\ {\isacharparenleft}{\kern0pt}\isaconst{sri{\isacharunderscore}{\kern0pt}host{\isachardot}{\kern0pt}sri{\isacharunderscore}{\kern0pt}derives}\ \isavar{E}\ \isavar{ar}\ \isavar{ante}\ {\isacharparenleft}{\kern0pt}\isaconst{sri{\isacharunderscore}{\kern0pt}tab{\isachardot}{\kern0pt}sgf{\isacharunderscore}{\kern0pt}gfix}\ \isavar{E}\ \isavar{ar}{\isacharparenright}{\kern0pt}\ {\isacharparenleft}{\kern0pt}{\isasymlambda}{\isacharunderscore}{\kern0pt}\ {\isacharunderscore}{\kern0pt}{\isachardot}{\kern0pt}\ {\isacharbrackleft}{\kern0pt}{\isacharbrackright}{\kern0pt}{\isacharparenright}{\kern0pt}{\isacharparenright}{\kern0pt}\ {\isasymemptyset}\ \isaconst{ConIGA}}%
}%
\SNIP{SIGA-Paper-Statements:context:g2t+1-0}{%
\isakeywordONE{context}\isamarkupfalse%
\ g{\isadigit{2}}t%
}%
\SNIP{SIGA-Paper-Statements:thm:hg2-goedel2+1-0}{%
\isakeywordONE{thm}\isamarkupfalse%
\ hg{\isadigit{2}}{\isacharunderscore}{\kern0pt}goedel{\isadigit{2}}%
\isanewline%
}%
\SNIP{SIGA-Paper-Statements:thm:hg2-goedel2+1-1}{%
\isa{{\isasymlbrakk}\isaconst{g{\isadigit{2}}t}\ \isavar{L}\ \isavar{D}\ \isavar{ent}{\isacharsemicolon}{\kern0pt}\ {\isasymnot}\ \isavar{ent}\ {\isasymemptyset}\ {\isacharparenleft}{\kern0pt}\isactrlbold {\isadigit{0}}\ \isactrlbold {\isacharequal}{\kern0pt}\ \isactrlbold n{\isadigit{1}}{\isacharparenright}{\kern0pt}{\isasymrbrakk}\ {\isasymLongrightarrow}\ {\isasymnot}\ \isavar{ent}\ {\isasymemptyset}\ {\isacharparenleft}{\kern0pt}\isactrlbold A\ \isactrlbold {\isasymcdot}\ {\isacharparenleft}{\kern0pt}\isactrlbold {\isasymlambda}{\isacharparenleft}{\kern0pt}\isactrlbold {\isasymnot}\isaconst{iChkD}\ {\isacharparenleft}{\kern0pt}\isaconst{drvChkIdxG}\ \isavar{L}{\isacharparenright}{\kern0pt}\ \isactrlbold v\isactrlsub {\isadigit{0}}\ \isaconst{cEq{\isadigit{0}}{\isadigit{1}}}{\isacharparenright}{\kern0pt}{\isacharparenright}{\kern0pt}{\isacharparenright}{\kern0pt}}%
}%
\SNIP{SIGA-Paper-Statements:context:sdt-hostR+1-0}{%
\isakeywordONE{context}\isamarkupfalse%
\ sdt{\isacharunderscore}{\kern0pt}hostR%
}%
\SNIP{SIGA-Paper-Statements:thm:sdt-hostR-incl-full+1-0}{%
\isakeywordONE{thm}\isamarkupfalse%
\ sdt{\isacharunderscore}{\kern0pt}hostR{\isacharunderscore}{\kern0pt}incl{\isacharunderscore}{\kern0pt}full%
\isanewline%
}%
\SNIP{SIGA-Paper-Statements:thm:sdt-hostR-incl-full+1-1}{%
\isa{{\isasymlbrakk}\isaconst{sdt{\isacharunderscore}{\kern0pt}hostR}\ \isavar{slt}\ \isavar{sR}\ \isavar{E}\ \isavar{ar}\ \isavar{lv}\ \isavar{ante}{\isacharsemicolon}{\kern0pt}\ \isaconst{prf{\isacharunderscore}{\kern0pt}derives{\isachardot}{\kern0pt}entails}\ {\isacharparenleft}{\kern0pt}\isaconst{sri{\isacharunderscore}{\kern0pt}host{\isachardot}{\kern0pt}sri{\isacharunderscore}{\kern0pt}derives}\ \isavar{E}\ \isavar{ar}\ \isavar{ante}\ {\isacharparenleft}{\kern0pt}\isaconst{sri{\isacharunderscore}{\kern0pt}tab{\isachardot}{\kern0pt}sdt{\isacharunderscore}{\kern0pt}gfixR}\ \isavar{E}{\isacharparenright}{\kern0pt}\ \isavar{bnd}{\isacharparenright}{\kern0pt}\ \isavar{{\isasymGamma}}\ \isavar{c}{\isasymrbrakk}\ {\isasymLongrightarrow}\ \isaconst{prf{\isacharunderscore}{\kern0pt}derives{\isachardot}{\kern0pt}entails}\ {\isacharparenleft}{\kern0pt}\isaconst{sri{\isacharunderscore}{\kern0pt}host{\isachardot}{\kern0pt}sri{\isacharunderscore}{\kern0pt}derives}\ \isavar{E}\ \isavar{ar}\ \isavar{ante}\ {\isacharparenleft}{\kern0pt}\isaconst{sri{\isacharunderscore}{\kern0pt}tab{\isachardot}{\kern0pt}sgf{\isacharunderscore}{\kern0pt}gfix}\ \isavar{E}\ \isavar{ar}{\isacharparenright}{\kern0pt}\ \isavar{bnd}{\isacharparenright}{\kern0pt}\ \isavar{{\isasymGamma}}\ \isavar{c}}%
}%
\SNIP{SIGA-Paper-Statements:context:sds-host+1-0}{%
\isakeywordONE{context}\isamarkupfalse%
\ sds{\isacharunderscore}{\kern0pt}host%
}%
\SNIP{SIGA-Paper-Statements:thm:sds-derives-def+1-0}{%
\isakeywordONE{thm}\isamarkupfalse%
\ sds{\isacharunderscore}{\kern0pt}derives{\isacharunderscore}{\kern0pt}def%
\isanewline%
}%
\SNIP{SIGA-Paper-Statements:thm:sds-derives-def+1-1}{%
\isa{\isaconst{sds{\isacharunderscore}{\kern0pt}host}\ \isavar{slt}\ \isavar{sR}\ \isavar{E}\ \isavar{ar}\ \isavar{lv}\ \isavar{ante}\ {\isasymLongrightarrow}\ \isaconst{sds{\isacharunderscore}{\kern0pt}host{\isachardot}{\kern0pt}sds{\isacharunderscore}{\kern0pt}derives}\ \isavar{E}\ \isavar{ar}\ \isavar{ante}\ \isavar{bnd}\ \isavar{P}\ \isavar{{\isasymGamma}}\ \isavar{c}\ {\isacharequal}{\kern0pt}\ {\isacharparenleft}{\kern0pt}\isaconst{sri{\isacharunderscore}{\kern0pt}tab{\isachardot}{\kern0pt}sds{\isacharunderscore}{\kern0pt}satS}\ \isavar{E}\ \isavar{ar}\ \isavar{{\isasymGamma}}\ {\isasymand}\ \isaconst{sri{\isacharunderscore}{\kern0pt}tab{\isachardot}{\kern0pt}sds{\isacharunderscore}{\kern0pt}satA}\ \isavar{E}\ \isavar{ar}\ \isavar{c}\ {\isadigit{0}}\ {\isasymand}\ {\isacharparenleft}{\kern0pt}\isavar{P}\ {\isasymD}{\isasymlbrakk}\isavar{{\isasymGamma}}\ {\isasymturnstile}\ \isavar{c}{\isasymrbrakk}\ {\isasymor}\ \isaconst{sri{\isacharunderscore}{\kern0pt}tab{\isachardot}{\kern0pt}sds{\isacharunderscore}{\kern0pt}wrows}\ \isavar{E}\ \isavar{ar}\ \isavar{P}\ \isavar{{\isasymGamma}}\ \isavar{c}\ {\isasymor}\ \isaconst{sri{\isacharunderscore}{\kern0pt}tab{\isachardot}{\kern0pt}sri{\isacharunderscore}{\kern0pt}nind}\ \isavar{E}\ \isavar{P}\ \isavar{{\isasymGamma}}\ \isavar{c}\ {\isasymor}\ \isaconst{sri{\isacharunderscore}{\kern0pt}tab{\isachardot}{\kern0pt}sri{\isacharunderscore}{\kern0pt}IB}\ \isavar{E}\ \isavar{ar}\ \isavar{ante}\ \isavar{bnd}\ \isavar{P}\ \isavar{{\isasymGamma}}\ \isavar{c}\ {\isasymor}\ \isaconst{sri{\isacharunderscore}{\kern0pt}tab{\isachardot}{\kern0pt}sri{\isacharunderscore}{\kern0pt}E}\ \isavar{E}\ \isavar{ar}\ \isavar{ante}\ \isavar{P}\ \isavar{{\isasymGamma}}\ \isavar{c}\ {\isasymor}\ \isaconst{sri{\isacharunderscore}{\kern0pt}tab{\isachardot}{\kern0pt}sgf{\isacharunderscore}{\kern0pt}gfix}\ \isavar{E}\ \isavar{ar}\ \isavar{P}\ \isavar{{\isasymGamma}}\ \isavar{c}{\isacharparenright}{\kern0pt}{\isacharparenright}{\kern0pt}}%
}%
\SNIP{SIGA-Paper-Statements:thm:sds-derivesR-def+1-0}{%
\isakeywordONE{thm}\isamarkupfalse%
\ sds{\isacharunderscore}{\kern0pt}derivesR{\isacharunderscore}{\kern0pt}def%
\isanewline%
}%
\SNIP{SIGA-Paper-Statements:thm:sds-derivesR-def+1-1}{%
\isa{\isaconst{sds{\isacharunderscore}{\kern0pt}host}\ \isavar{slt}\ \isavar{sR}\ \isavar{E}\ \isavar{ar}\ \isavar{lv}\ \isavar{ante}\ {\isasymLongrightarrow}\ \isaconst{sds{\isacharunderscore}{\kern0pt}host{\isachardot}{\kern0pt}sds{\isacharunderscore}{\kern0pt}derivesR}\ \isavar{E}\ \isavar{ar}\ \isavar{ante}\ \isavar{bnd}\ \isavar{P}\ \isavar{{\isasymGamma}}\ \isavar{c}\ {\isacharequal}{\kern0pt}\ {\isacharparenleft}{\kern0pt}\isavar{P}\ {\isasymD}{\isasymlbrakk}\isavar{{\isasymGamma}}\ {\isasymturnstile}\ \isavar{c}{\isasymrbrakk}\ {\isasymor}\ \isaconst{sri{\isacharunderscore}{\kern0pt}tab{\isachardot}{\kern0pt}sds{\isacharunderscore}{\kern0pt}wrows}\ \isavar{E}\ \isavar{ar}\ \isavar{P}\ \isavar{{\isasymGamma}}\ \isavar{c}\ {\isasymor}\ \isaconst{sri{\isacharunderscore}{\kern0pt}tab{\isachardot}{\kern0pt}sri{\isacharunderscore}{\kern0pt}nind}\ \isavar{E}\ \isavar{P}\ \isavar{{\isasymGamma}}\ \isavar{c}\ {\isasymor}\ \isaconst{sri{\isacharunderscore}{\kern0pt}tab{\isachardot}{\kern0pt}sri{\isacharunderscore}{\kern0pt}IB}\ \isavar{E}\ \isavar{ar}\ \isavar{ante}\ \isavar{bnd}\ \isavar{P}\ \isavar{{\isasymGamma}}\ \isavar{c}\ {\isasymor}\ \isaconst{sri{\isacharunderscore}{\kern0pt}tab{\isachardot}{\kern0pt}sri{\isacharunderscore}{\kern0pt}E}\ \isavar{E}\ \isavar{ar}\ \isavar{ante}\ \isavar{P}\ \isavar{{\isasymGamma}}\ \isavar{c}\ {\isasymor}\ \isaconst{sri{\isacharunderscore}{\kern0pt}tab{\isachardot}{\kern0pt}sgf{\isacharunderscore}{\kern0pt}gfix}\ \isavar{E}\ \isavar{ar}\ \isavar{P}\ \isavar{{\isasymGamma}}\ \isavar{c}{\isacharparenright}{\kern0pt}}%
}%
\SNIP{SIGA-Paper-Statements:context:sgf-ex+1-0}{%
\isakeywordONE{context}\isamarkupfalse%
\ sgf{\isacharunderscore}{\kern0pt}ex%
}%
\SNIP{SIGA-Paper-Statements:thm:sgr-acc-ind+1-0}{%
\isakeywordONE{thm}\isamarkupfalse%
\ sgr{\isacharunderscore}{\kern0pt}acc{\isacharunderscore}{\kern0pt}ind%
\isanewline%
}%
\SNIP{SIGA-Paper-Statements:thm:sgr-acc-ind+1-1}{%
\isa{{\isasymlbrakk}\isaconst{sgf{\isacharunderscore}{\kern0pt}ex}\ \isavar{slt}\ \isavar{sR}\ \isavar{E}\ \isavar{ar}\ \isavar{lv}\ \isavar{ante}\ \isavar{k{\isadigit{0}}{\isachardot}{\kern0pt}{\isadigit{0}}}{\isacharsemicolon}{\kern0pt}\ \isaconst{wfcW}\ {\isacharparenleft}{\kern0pt}\isaconst{wftx}\ \isavar{E}{\isacharparenright}{\kern0pt}\ \isavar{{\isasymGamma}}{\isacharsemicolon}{\kern0pt}\ \isaconst{wftx}\ \isavar{E}\ \isavar{c}{\isacharsemicolon}{\kern0pt}\ \isaconst{prf{\isacharunderscore}{\kern0pt}derives{\isachardot}{\kern0pt}entails}\ {\isacharparenleft}{\kern0pt}\isaconst{sri{\isacharunderscore}{\kern0pt}host{\isachardot}{\kern0pt}sri{\isacharunderscore}{\kern0pt}derives}\ \isavar{E}\ \isavar{ar}\ \isavar{ante}\ {\isacharparenleft}{\kern0pt}\isaconst{sri{\isacharunderscore}{\kern0pt}tab{\isachardot}{\kern0pt}sgf{\isacharunderscore}{\kern0pt}gfix}\ \isavar{E}\ \isavar{ar}{\isacharparenright}{\kern0pt}\ {\isacharparenleft}{\kern0pt}{\isasymlambda}{\isacharunderscore}{\kern0pt}\ {\isacharunderscore}{\kern0pt}{\isachardot}{\kern0pt}\ {\isacharbrackleft}{\kern0pt}{\isacharbrackright}{\kern0pt}{\isacharparenright}{\kern0pt}{\isacharparenright}{\kern0pt}\ \isavar{{\isasymGamma}}\ {\isacharparenleft}{\kern0pt}\isaconst{sgf{\isacharunderscore}{\kern0pt}Gfix}\ {\isacharparenleft}{\kern0pt}\isaconst{sgf{\isacharunderscore}{\kern0pt}ex{\isachardot}{\kern0pt}sgf{\isacharunderscore}{\kern0pt}accPhi}\ \isavar{k{\isadigit{0}}{\isachardot}{\kern0pt}{\isadigit{0}}}{\isacharparenright}{\kern0pt}\ \isactrlbold {\isasymcdot}\ \isavar{x}{\isacharparenright}{\kern0pt}{\isacharsemicolon}{\kern0pt}\ \isaconst{prf{\isacharunderscore}{\kern0pt}derives{\isachardot}{\kern0pt}entails}\ {\isacharparenleft}{\kern0pt}\isaconst{sri{\isacharunderscore}{\kern0pt}host{\isachardot}{\kern0pt}sri{\isacharunderscore}{\kern0pt}derives}\ \isavar{E}\ \isavar{ar}\ \isavar{ante}\ {\isacharparenleft}{\kern0pt}\isaconst{sri{\isacharunderscore}{\kern0pt}tab{\isachardot}{\kern0pt}sgf{\isacharunderscore}{\kern0pt}gfix}\ \isavar{E}\ \isavar{ar}{\isacharparenright}{\kern0pt}\ {\isacharparenleft}{\kern0pt}{\isasymlambda}{\isacharunderscore}{\kern0pt}\ {\isacharunderscore}{\kern0pt}{\isachardot}{\kern0pt}\ {\isacharbrackleft}{\kern0pt}{\isacharbrackright}{\kern0pt}{\isacharparenright}{\kern0pt}{\isacharparenright}{\kern0pt}\ \isavar{{\isasymGamma}}\ {\isacharparenleft}{\kern0pt}\isavar{x}\ \isactrlbold N{\isacharparenright}{\kern0pt}{\isacharsemicolon}{\kern0pt}\ {\isasymAnd}\isabound{{\isasymDelta}}\ \isabound{z}{\isachardot}{\kern0pt}\ {\isasymlbrakk}\isaconst{wfcW}\ {\isacharparenleft}{\kern0pt}\isaconst{wftx}\ \isavar{E}{\isacharparenright}{\kern0pt}\ \isabound{{\isasymDelta}}{\isacharsemicolon}{\kern0pt}\ {\isasymAnd}\isabound{{\isasymphi}}{\isachardot}{\kern0pt}\ \isaconst{prf{\isacharunderscore}{\kern0pt}derives{\isachardot}{\kern0pt}entails}\ {\isacharparenleft}{\kern0pt}\isaconst{sri{\isacharunderscore}{\kern0pt}host{\isachardot}{\kern0pt}sri{\isacharunderscore}{\kern0pt}derives}\ \isavar{E}\ \isavar{ar}\ \isavar{ante}\ {\isacharparenleft}{\kern0pt}\isaconst{sri{\isacharunderscore}{\kern0pt}tab{\isachardot}{\kern0pt}sgf{\isacharunderscore}{\kern0pt}gfix}\ \isavar{E}\ \isavar{ar}{\isacharparenright}{\kern0pt}\ {\isacharparenleft}{\kern0pt}{\isasymlambda}{\isacharunderscore}{\kern0pt}\ {\isacharunderscore}{\kern0pt}{\isachardot}{\kern0pt}\ {\isacharbrackleft}{\kern0pt}{\isacharbrackright}{\kern0pt}{\isacharparenright}{\kern0pt}{\isacharparenright}{\kern0pt}\ \isavar{{\isasymGamma}}\ \isabound{{\isasymphi}}\ {\isasymLongrightarrow}\ \isaconst{prf{\isacharunderscore}{\kern0pt}derives{\isachardot}{\kern0pt}entails}\ {\isacharparenleft}{\kern0pt}\isaconst{sri{\isacharunderscore}{\kern0pt}host{\isachardot}{\kern0pt}sri{\isacharunderscore}{\kern0pt}derives}\ \isavar{E}\ \isavar{ar}\ \isavar{ante}\ {\isacharparenleft}{\kern0pt}\isaconst{sri{\isacharunderscore}{\kern0pt}tab{\isachardot}{\kern0pt}sgf{\isacharunderscore}{\kern0pt}gfix}\ \isavar{E}\ \isavar{ar}{\isacharparenright}{\kern0pt}\ {\isacharparenleft}{\kern0pt}{\isasymlambda}{\isacharunderscore}{\kern0pt}\ {\isacharunderscore}{\kern0pt}{\isachardot}{\kern0pt}\ {\isacharbrackleft}{\kern0pt}{\isacharbrackright}{\kern0pt}{\isacharparenright}{\kern0pt}{\isacharparenright}{\kern0pt}\ \isabound{{\isasymDelta}}\ \isabound{{\isasymphi}}{\isacharsemicolon}{\kern0pt}\ \isaconst{wft}\ \isabound{z}{\isacharsemicolon}{\kern0pt}\ \isaconst{prf{\isacharunderscore}{\kern0pt}derives{\isachardot}{\kern0pt}entails}\ {\isacharparenleft}{\kern0pt}\isaconst{sri{\isacharunderscore}{\kern0pt}host{\isachardot}{\kern0pt}sri{\isacharunderscore}{\kern0pt}derives}\ \isavar{E}\ \isavar{ar}\ \isavar{ante}\ {\isacharparenleft}{\kern0pt}\isaconst{sri{\isacharunderscore}{\kern0pt}tab{\isachardot}{\kern0pt}sgf{\isacharunderscore}{\kern0pt}gfix}\ \isavar{E}\ \isavar{ar}{\isacharparenright}{\kern0pt}\ {\isacharparenleft}{\kern0pt}{\isasymlambda}{\isacharunderscore}{\kern0pt}\ {\isacharunderscore}{\kern0pt}{\isachardot}{\kern0pt}\ {\isacharbrackleft}{\kern0pt}{\isacharbrackright}{\kern0pt}{\isacharparenright}{\kern0pt}{\isacharparenright}{\kern0pt}\ \isabound{{\isasymDelta}}\ {\isacharparenleft}{\kern0pt}\isabound{z}\ \isactrlbold N{\isacharparenright}{\kern0pt}{\isacharsemicolon}{\kern0pt}\ \isaconst{prf{\isacharunderscore}{\kern0pt}derives{\isachardot}{\kern0pt}entails}\ {\isacharparenleft}{\kern0pt}\isaconst{sri{\isacharunderscore}{\kern0pt}host{\isachardot}{\kern0pt}sri{\isacharunderscore}{\kern0pt}derives}\ \isavar{E}\ \isavar{ar}\ \isavar{ante}\ {\isacharparenleft}{\kern0pt}\isaconst{sri{\isacharunderscore}{\kern0pt}tab{\isachardot}{\kern0pt}sgf{\isacharunderscore}{\kern0pt}gfix}\ \isavar{E}\ \isavar{ar}{\isacharparenright}{\kern0pt}\ {\isacharparenleft}{\kern0pt}{\isasymlambda}{\isacharunderscore}{\kern0pt}\ {\isacharunderscore}{\kern0pt}{\isachardot}{\kern0pt}\ {\isacharbrackleft}{\kern0pt}{\isacharbrackright}{\kern0pt}{\isacharparenright}{\kern0pt}{\isacharparenright}{\kern0pt}\ \isabound{{\isasymDelta}}\ {\isacharparenleft}{\kern0pt}\isaconst{sgf{\isacharunderscore}{\kern0pt}ex{\isachardot}{\kern0pt}sgf{\isacharunderscore}{\kern0pt}accBd}\ \isavar{k{\isadigit{0}}{\isachardot}{\kern0pt}{\isadigit{0}}}\ \isabound{z}\ {\isacharparenleft}{\kern0pt}\isactrlbold {\isasymlambda}\isavar{c}{\isacharparenright}{\kern0pt}{\isacharparenright}{\kern0pt}{\isasymrbrakk}\ {\isasymLongrightarrow}\ \isaconst{prf{\isacharunderscore}{\kern0pt}derives{\isachardot}{\kern0pt}entails}\ {\isacharparenleft}{\kern0pt}\isaconst{sri{\isacharunderscore}{\kern0pt}host{\isachardot}{\kern0pt}sri{\isacharunderscore}{\kern0pt}derives}\ \isavar{E}\ \isavar{ar}\ \isavar{ante}\ {\isacharparenleft}{\kern0pt}\isaconst{sri{\isacharunderscore}{\kern0pt}tab{\isachardot}{\kern0pt}sgf{\isacharunderscore}{\kern0pt}gfix}\ \isavar{E}\ \isavar{ar}{\isacharparenright}{\kern0pt}\ {\isacharparenleft}{\kern0pt}{\isasymlambda}{\isacharunderscore}{\kern0pt}\ {\isacharunderscore}{\kern0pt}{\isachardot}{\kern0pt}\ {\isacharbrackleft}{\kern0pt}{\isacharbrackright}{\kern0pt}{\isacharparenright}{\kern0pt}{\isacharparenright}{\kern0pt}\ \isabound{{\isasymDelta}}\ {\isacharparenleft}{\kern0pt}\isaconst{bsub}\ \isabound{z}\ \isavar{c}{\isacharparenright}{\kern0pt}{\isasymrbrakk}\ {\isasymLongrightarrow}\ \isaconst{prf{\isacharunderscore}{\kern0pt}derives{\isachardot}{\kern0pt}entails}\ {\isacharparenleft}{\kern0pt}\isaconst{sri{\isacharunderscore}{\kern0pt}host{\isachardot}{\kern0pt}sri{\isacharunderscore}{\kern0pt}derives}\ \isavar{E}\ \isavar{ar}\ \isavar{ante}\ {\isacharparenleft}{\kern0pt}\isaconst{sri{\isacharunderscore}{\kern0pt}tab{\isachardot}{\kern0pt}sgf{\isacharunderscore}{\kern0pt}gfix}\ \isavar{E}\ \isavar{ar}{\isacharparenright}{\kern0pt}\ {\isacharparenleft}{\kern0pt}{\isasymlambda}{\isacharunderscore}{\kern0pt}\ {\isacharunderscore}{\kern0pt}{\isachardot}{\kern0pt}\ {\isacharbrackleft}{\kern0pt}{\isacharbrackright}{\kern0pt}{\isacharparenright}{\kern0pt}{\isacharparenright}{\kern0pt}\ \isavar{{\isasymGamma}}\ {\isacharparenleft}{\kern0pt}\isaconst{bsub}\ \isavar{x}\ \isavar{c}{\isacharparenright}{\kern0pt}}%
}%
\SNIP{SIGA-Paper-Statements:thm:sgr-BdE0+1-0}{%
\isakeywordONE{thm}\isamarkupfalse%
\ sgr{\isacharunderscore}{\kern0pt}BdE{\isadigit{0}}%
\isanewline%
}%
\SNIP{SIGA-Paper-Statements:thm:sgr-BdE0+1-1}{%
\isa{{\isasymlbrakk}\isaconst{sgf{\isacharunderscore}{\kern0pt}ex}\ \isavar{slt}\ \isavar{sR}\ \isavar{E}\ \isavar{ar}\ \isavar{lv}\ \isavar{ante}\ \isavar{k{\isadigit{0}}{\isachardot}{\kern0pt}{\isadigit{0}}}{\isacharsemicolon}{\kern0pt}\ \isaconst{prf{\isacharunderscore}{\kern0pt}derives{\isachardot}{\kern0pt}entails}\ {\isacharparenleft}{\kern0pt}\isaconst{sri{\isacharunderscore}{\kern0pt}host{\isachardot}{\kern0pt}sri{\isacharunderscore}{\kern0pt}derives}\ \isavar{E}\ \isavar{ar}\ \isavar{ante}\ {\isacharparenleft}{\kern0pt}\isaconst{sri{\isacharunderscore}{\kern0pt}tab{\isachardot}{\kern0pt}sgf{\isacharunderscore}{\kern0pt}gfix}\ \isavar{E}\ \isavar{ar}{\isacharparenright}{\kern0pt}\ {\isacharparenleft}{\kern0pt}{\isasymlambda}{\isacharunderscore}{\kern0pt}\ {\isacharunderscore}{\kern0pt}{\isachardot}{\kern0pt}\ {\isacharbrackleft}{\kern0pt}{\isacharbrackright}{\kern0pt}{\isacharparenright}{\kern0pt}{\isacharparenright}{\kern0pt}\ \isavar{{\isasymDelta}}\ {\isacharparenleft}{\kern0pt}\isaconst{sgf{\isacharunderscore}{\kern0pt}ex{\isachardot}{\kern0pt}sgf{\isacharunderscore}{\kern0pt}accBd}\ \isavar{k{\isadigit{0}}{\isachardot}{\kern0pt}{\isadigit{0}}}\ \isavar{x}\ {\isacharparenleft}{\kern0pt}\isactrlbold {\isasymlambda}\isavar{c}{\isacharparenright}{\kern0pt}{\isacharparenright}{\kern0pt}{\isacharsemicolon}{\kern0pt}\ \isaconst{prf{\isacharunderscore}{\kern0pt}derives{\isachardot}{\kern0pt}entails}\ {\isacharparenleft}{\kern0pt}\isaconst{sri{\isacharunderscore}{\kern0pt}host{\isachardot}{\kern0pt}sri{\isacharunderscore}{\kern0pt}derives}\ \isavar{E}\ \isavar{ar}\ \isavar{ante}\ {\isacharparenleft}{\kern0pt}\isaconst{sri{\isacharunderscore}{\kern0pt}tab{\isachardot}{\kern0pt}sgf{\isacharunderscore}{\kern0pt}gfix}\ \isavar{E}\ \isavar{ar}{\isacharparenright}{\kern0pt}\ {\isacharparenleft}{\kern0pt}{\isasymlambda}{\isacharunderscore}{\kern0pt}\ {\isacharunderscore}{\kern0pt}{\isachardot}{\kern0pt}\ {\isacharbrackleft}{\kern0pt}{\isacharbrackright}{\kern0pt}{\isacharparenright}{\kern0pt}{\isacharparenright}{\kern0pt}\ \isavar{{\isasymDelta}}\ {\isacharparenleft}{\kern0pt}\isavar{m}\ \isactrlbold N{\isacharparenright}{\kern0pt}{\isacharsemicolon}{\kern0pt}\ \isaconst{prf{\isacharunderscore}{\kern0pt}derives{\isachardot}{\kern0pt}entails}\ {\isacharparenleft}{\kern0pt}\isaconst{sri{\isacharunderscore}{\kern0pt}host{\isachardot}{\kern0pt}sri{\isacharunderscore}{\kern0pt}derives}\ \isavar{E}\ \isavar{ar}\ \isavar{ante}\ {\isacharparenleft}{\kern0pt}\isaconst{sri{\isacharunderscore}{\kern0pt}tab{\isachardot}{\kern0pt}sgf{\isacharunderscore}{\kern0pt}gfix}\ \isavar{E}\ \isavar{ar}{\isacharparenright}{\kern0pt}\ {\isacharparenleft}{\kern0pt}{\isasymlambda}{\isacharunderscore}{\kern0pt}\ {\isacharunderscore}{\kern0pt}{\isachardot}{\kern0pt}\ {\isacharbrackleft}{\kern0pt}{\isacharbrackright}{\kern0pt}{\isacharparenright}{\kern0pt}{\isacharparenright}{\kern0pt}\ \isavar{{\isasymDelta}}\ {\isacharparenleft}{\kern0pt}\isavar{ante}\ \isavar{k{\isadigit{0}}{\isachardot}{\kern0pt}{\isadigit{0}}}\ {\isacharbrackleft}{\kern0pt}\isavar{x}{\isacharcomma}{\kern0pt}\ \isavar{m}{\isacharbrackright}{\kern0pt}{\isacharparenright}{\kern0pt}{\isasymrbrakk}\ {\isasymLongrightarrow}\ \isaconst{prf{\isacharunderscore}{\kern0pt}derives{\isachardot}{\kern0pt}entails}\ {\isacharparenleft}{\kern0pt}\isaconst{sri{\isacharunderscore}{\kern0pt}host{\isachardot}{\kern0pt}sri{\isacharunderscore}{\kern0pt}derives}\ \isavar{E}\ \isavar{ar}\ \isavar{ante}\ {\isacharparenleft}{\kern0pt}\isaconst{sri{\isacharunderscore}{\kern0pt}tab{\isachardot}{\kern0pt}sgf{\isacharunderscore}{\kern0pt}gfix}\ \isavar{E}\ \isavar{ar}{\isacharparenright}{\kern0pt}\ {\isacharparenleft}{\kern0pt}{\isasymlambda}{\isacharunderscore}{\kern0pt}\ {\isacharunderscore}{\kern0pt}{\isachardot}{\kern0pt}\ {\isacharbrackleft}{\kern0pt}{\isacharbrackright}{\kern0pt}{\isacharparenright}{\kern0pt}{\isacharparenright}{\kern0pt}\ \isavar{{\isasymDelta}}\ {\isacharparenleft}{\kern0pt}\isaconst{bsub}\ \isavar{m}\ \isavar{c}{\isacharparenright}{\kern0pt}}%
}%
\SNIP{SIGA-Paper-Statements:thm:sgr-RI-to-D+1-0}{%
\isakeywordONE{thm}\isamarkupfalse%
\ sgr{\isacharunderscore}{\kern0pt}RI{\isacharunderscore}{\kern0pt}to{\isacharunderscore}{\kern0pt}D%
\isanewline%
}%
\SNIP{SIGA-Paper-Statements:thm:sgr-RI-to-D+1-1}{%
\isa{{\isasymlbrakk}\isaconst{sgf{\isacharunderscore}{\kern0pt}ex}\ \isavar{slt}\ \isavar{sR}\ \isavar{E}\ \isavar{ar}\ \isavar{lv}\ \isavar{ante}\ \isavar{k{\isadigit{0}}{\isachardot}{\kern0pt}{\isadigit{0}}}{\isacharsemicolon}{\kern0pt}\ \isaconst{Syntax{\isacharunderscore}{\kern0pt}Term{\isachardot}{\kern0pt}closed}\ \isavar{D}{\isacharsemicolon}{\kern0pt}\ \isaconst{wft}\ \isavar{D}{\isacharsemicolon}{\kern0pt}\ {\isasymAnd}\isabound{{\isasymDelta}}\ \isabound{y}\ \isabound{x}{\isachardot}{\kern0pt}\ {\isasymlbrakk}\isaconst{prf{\isacharunderscore}{\kern0pt}derives{\isachardot}{\kern0pt}entails}\ {\isacharparenleft}{\kern0pt}\isaconst{sri{\isacharunderscore}{\kern0pt}host{\isachardot}{\kern0pt}sri{\isacharunderscore}{\kern0pt}derives}\ \isavar{E}\ \isavar{ar}\ \isavar{ante}\ {\isacharparenleft}{\kern0pt}\isaconst{sri{\isacharunderscore}{\kern0pt}tab{\isachardot}{\kern0pt}sgf{\isacharunderscore}{\kern0pt}gfix}\ \isavar{E}\ \isavar{ar}{\isacharparenright}{\kern0pt}\ {\isacharparenleft}{\kern0pt}{\isasymlambda}{\isacharunderscore}{\kern0pt}\ {\isacharunderscore}{\kern0pt}{\isachardot}{\kern0pt}\ {\isacharbrackleft}{\kern0pt}{\isacharbrackright}{\kern0pt}{\isacharparenright}{\kern0pt}{\isacharparenright}{\kern0pt}\ \isabound{{\isasymDelta}}\ {\isacharparenleft}{\kern0pt}\isabound{y}\ \isactrlbold N{\isacharparenright}{\kern0pt}{\isacharsemicolon}{\kern0pt}\ \isaconst{prf{\isacharunderscore}{\kern0pt}derives{\isachardot}{\kern0pt}entails}\ {\isacharparenleft}{\kern0pt}\isaconst{sri{\isacharunderscore}{\kern0pt}host{\isachardot}{\kern0pt}sri{\isacharunderscore}{\kern0pt}derives}\ \isavar{E}\ \isavar{ar}\ \isavar{ante}\ {\isacharparenleft}{\kern0pt}\isaconst{sri{\isacharunderscore}{\kern0pt}tab{\isachardot}{\kern0pt}sgf{\isacharunderscore}{\kern0pt}gfix}\ \isavar{E}\ \isavar{ar}{\isacharparenright}{\kern0pt}\ {\isacharparenleft}{\kern0pt}{\isasymlambda}{\isacharunderscore}{\kern0pt}\ {\isacharunderscore}{\kern0pt}{\isachardot}{\kern0pt}\ {\isacharbrackleft}{\kern0pt}{\isacharbrackright}{\kern0pt}{\isacharparenright}{\kern0pt}{\isacharparenright}{\kern0pt}\ \isabound{{\isasymDelta}}\ {\isacharparenleft}{\kern0pt}\isabound{x}\ \isactrlbold N{\isacharparenright}{\kern0pt}{\isasymrbrakk}\ {\isasymLongrightarrow}\ \isaconst{prf{\isacharunderscore}{\kern0pt}derives{\isachardot}{\kern0pt}entails}\ {\isacharparenleft}{\kern0pt}\isaconst{sri{\isacharunderscore}{\kern0pt}host{\isachardot}{\kern0pt}sri{\isacharunderscore}{\kern0pt}derives}\ \isavar{E}\ \isavar{ar}\ \isavar{ante}\ {\isacharparenleft}{\kern0pt}\isaconst{sri{\isacharunderscore}{\kern0pt}tab{\isachardot}{\kern0pt}sgf{\isacharunderscore}{\kern0pt}gfix}\ \isavar{E}\ \isavar{ar}{\isacharparenright}{\kern0pt}\ {\isacharparenleft}{\kern0pt}{\isasymlambda}{\isacharunderscore}{\kern0pt}\ {\isacharunderscore}{\kern0pt}{\isachardot}{\kern0pt}\ {\isacharbrackleft}{\kern0pt}{\isacharbrackright}{\kern0pt}{\isacharparenright}{\kern0pt}{\isacharparenright}{\kern0pt}\ \isabound{{\isasymDelta}}\ {\isacharparenleft}{\kern0pt}\isavar{D}\ \isactrlbold {\isasymcdot}\ \isabound{y}\ \isactrlbold {\isasymcdot}\ \isabound{x}\ \isactrlbold {\isasymor}\ \isactrlbold {\isasymnot}\isavar{D}\ \isactrlbold {\isasymcdot}\ \isabound{y}\ \isactrlbold {\isasymcdot}\ \isabound{x}{\isacharparenright}{\kern0pt}{\isacharsemicolon}{\kern0pt}\ {\isasymAnd}\isabound{{\isasymDelta}}\ \isabound{x}\ \isabound{y}{\isachardot}{\kern0pt}\ {\isasymlbrakk}\isaconst{prf{\isacharunderscore}{\kern0pt}derives{\isachardot}{\kern0pt}entails}\ {\isacharparenleft}{\kern0pt}\isaconst{sri{\isacharunderscore}{\kern0pt}host{\isachardot}{\kern0pt}sri{\isacharunderscore}{\kern0pt}derives}\ \isavar{E}\ \isavar{ar}\ \isavar{ante}\ {\isacharparenleft}{\kern0pt}\isaconst{sri{\isacharunderscore}{\kern0pt}tab{\isachardot}{\kern0pt}sgf{\isacharunderscore}{\kern0pt}gfix}\ \isavar{E}\ \isavar{ar}{\isacharparenright}{\kern0pt}\ {\isacharparenleft}{\kern0pt}{\isasymlambda}{\isacharunderscore}{\kern0pt}\ {\isacharunderscore}{\kern0pt}{\isachardot}{\kern0pt}\ {\isacharbrackleft}{\kern0pt}{\isacharbrackright}{\kern0pt}{\isacharparenright}{\kern0pt}{\isacharparenright}{\kern0pt}\ \isabound{{\isasymDelta}}\ {\isacharparenleft}{\kern0pt}\isabound{x}\ \isactrlbold N{\isacharparenright}{\kern0pt}{\isacharsemicolon}{\kern0pt}\ \isaconst{prf{\isacharunderscore}{\kern0pt}derives{\isachardot}{\kern0pt}entails}\ {\isacharparenleft}{\kern0pt}\isaconst{sri{\isacharunderscore}{\kern0pt}host{\isachardot}{\kern0pt}sri{\isacharunderscore}{\kern0pt}derives}\ \isavar{E}\ \isavar{ar}\ \isavar{ante}\ {\isacharparenleft}{\kern0pt}\isaconst{sri{\isacharunderscore}{\kern0pt}tab{\isachardot}{\kern0pt}sgf{\isacharunderscore}{\kern0pt}gfix}\ \isavar{E}\ \isavar{ar}{\isacharparenright}{\kern0pt}\ {\isacharparenleft}{\kern0pt}{\isasymlambda}{\isacharunderscore}{\kern0pt}\ {\isacharunderscore}{\kern0pt}{\isachardot}{\kern0pt}\ {\isacharbrackleft}{\kern0pt}{\isacharbrackright}{\kern0pt}{\isacharparenright}{\kern0pt}{\isacharparenright}{\kern0pt}\ \isabound{{\isasymDelta}}\ {\isacharparenleft}{\kern0pt}\isabound{y}\ \isactrlbold N{\isacharparenright}{\kern0pt}{\isacharsemicolon}{\kern0pt}\ \isaconst{prf{\isacharunderscore}{\kern0pt}derives{\isachardot}{\kern0pt}entails}\ {\isacharparenleft}{\kern0pt}\isaconst{sri{\isacharunderscore}{\kern0pt}host{\isachardot}{\kern0pt}sri{\isacharunderscore}{\kern0pt}derives}\ \isavar{E}\ \isavar{ar}\ \isavar{ante}\ {\isacharparenleft}{\kern0pt}\isaconst{sri{\isacharunderscore}{\kern0pt}tab{\isachardot}{\kern0pt}sgf{\isacharunderscore}{\kern0pt}gfix}\ \isavar{E}\ \isavar{ar}{\isacharparenright}{\kern0pt}\ {\isacharparenleft}{\kern0pt}{\isasymlambda}{\isacharunderscore}{\kern0pt}\ {\isacharunderscore}{\kern0pt}{\isachardot}{\kern0pt}\ {\isacharbrackleft}{\kern0pt}{\isacharbrackright}{\kern0pt}{\isacharparenright}{\kern0pt}{\isacharparenright}{\kern0pt}\ \isabound{{\isasymDelta}}\ {\isacharparenleft}{\kern0pt}\isavar{D}\ \isactrlbold {\isasymcdot}\ \isabound{y}\ \isactrlbold {\isasymcdot}\ \isabound{x}{\isacharparenright}{\kern0pt}{\isasymrbrakk}\ {\isasymLongrightarrow}\ \isaconst{prf{\isacharunderscore}{\kern0pt}derives{\isachardot}{\kern0pt}entails}\ {\isacharparenleft}{\kern0pt}\isaconst{sri{\isacharunderscore}{\kern0pt}host{\isachardot}{\kern0pt}sri{\isacharunderscore}{\kern0pt}derives}\ \isavar{E}\ \isavar{ar}\ \isavar{ante}\ {\isacharparenleft}{\kern0pt}\isaconst{sri{\isacharunderscore}{\kern0pt}tab{\isachardot}{\kern0pt}sgf{\isacharunderscore}{\kern0pt}gfix}\ \isavar{E}\ \isavar{ar}{\isacharparenright}{\kern0pt}\ {\isacharparenleft}{\kern0pt}{\isasymlambda}{\isacharunderscore}{\kern0pt}\ {\isacharunderscore}{\kern0pt}{\isachardot}{\kern0pt}\ {\isacharbrackleft}{\kern0pt}{\isacharbrackright}{\kern0pt}{\isacharparenright}{\kern0pt}{\isacharparenright}{\kern0pt}\ \isabound{{\isasymDelta}}\ {\isacharparenleft}{\kern0pt}\isavar{ante}\ \isavar{k{\isadigit{0}}{\isachardot}{\kern0pt}{\isadigit{0}}}\ {\isacharbrackleft}{\kern0pt}\isabound{x}{\isacharcomma}{\kern0pt}\ \isabound{y}{\isacharbrackright}{\kern0pt}{\isacharparenright}{\kern0pt}{\isacharsemicolon}{\kern0pt}\ \isaconst{wfcW}\ {\isacharparenleft}{\kern0pt}\isaconst{wftx}\ \isavar{E}{\isacharparenright}{\kern0pt}\ \isavar{{\isasymGamma}}{\isacharsemicolon}{\kern0pt}\ \isaconst{prf{\isacharunderscore}{\kern0pt}derives{\isachardot}{\kern0pt}entails}\ {\isacharparenleft}{\kern0pt}\isaconst{sri{\isacharunderscore}{\kern0pt}host{\isachardot}{\kern0pt}sri{\isacharunderscore}{\kern0pt}derives}\ \isavar{E}\ \isavar{ar}\ \isavar{ante}\ {\isacharparenleft}{\kern0pt}\isaconst{sri{\isacharunderscore}{\kern0pt}tab{\isachardot}{\kern0pt}sgf{\isacharunderscore}{\kern0pt}gfix}\ \isavar{E}\ \isavar{ar}{\isacharparenright}{\kern0pt}\ {\isacharparenleft}{\kern0pt}{\isasymlambda}{\isacharunderscore}{\kern0pt}\ {\isacharunderscore}{\kern0pt}{\isachardot}{\kern0pt}\ {\isacharbrackleft}{\kern0pt}{\isacharbrackright}{\kern0pt}{\isacharparenright}{\kern0pt}{\isacharparenright}{\kern0pt}\ \isavar{{\isasymGamma}}\ {\isacharparenleft}{\kern0pt}\isaconst{sgf{\isacharunderscore}{\kern0pt}Gfix}\ {\isacharparenleft}{\kern0pt}\isaconst{sgf{\isacharunderscore}{\kern0pt}ex{\isachardot}{\kern0pt}sgf{\isacharunderscore}{\kern0pt}accPhi}\ \isavar{k{\isadigit{0}}{\isachardot}{\kern0pt}{\isadigit{0}}}{\isacharparenright}{\kern0pt}\ \isactrlbold {\isasymcdot}\ \isavar{x}{\isacharparenright}{\kern0pt}{\isacharsemicolon}{\kern0pt}\ \isaconst{prf{\isacharunderscore}{\kern0pt}derives{\isachardot}{\kern0pt}entails}\ {\isacharparenleft}{\kern0pt}\isaconst{sri{\isacharunderscore}{\kern0pt}host{\isachardot}{\kern0pt}sri{\isacharunderscore}{\kern0pt}derives}\ \isavar{E}\ \isavar{ar}\ \isavar{ante}\ {\isacharparenleft}{\kern0pt}\isaconst{sri{\isacharunderscore}{\kern0pt}tab{\isachardot}{\kern0pt}sgf{\isacharunderscore}{\kern0pt}gfix}\ \isavar{E}\ \isavar{ar}{\isacharparenright}{\kern0pt}\ {\isacharparenleft}{\kern0pt}{\isasymlambda}{\isacharunderscore}{\kern0pt}\ {\isacharunderscore}{\kern0pt}{\isachardot}{\kern0pt}\ {\isacharbrackleft}{\kern0pt}{\isacharbrackright}{\kern0pt}{\isacharparenright}{\kern0pt}{\isacharparenright}{\kern0pt}\ \isavar{{\isasymGamma}}\ {\isacharparenleft}{\kern0pt}\isavar{x}\ \isactrlbold N{\isacharparenright}{\kern0pt}{\isasymrbrakk}\ {\isasymLongrightarrow}\ \isaconst{prf{\isacharunderscore}{\kern0pt}derives{\isachardot}{\kern0pt}entails}\ {\isacharparenleft}{\kern0pt}\isaconst{sri{\isacharunderscore}{\kern0pt}host{\isachardot}{\kern0pt}sri{\isacharunderscore}{\kern0pt}derives}\ \isavar{E}\ \isavar{ar}\ \isavar{ante}\ {\isacharparenleft}{\kern0pt}\isaconst{sri{\isacharunderscore}{\kern0pt}tab{\isachardot}{\kern0pt}sgf{\isacharunderscore}{\kern0pt}gfix}\ \isavar{E}\ \isavar{ar}{\isacharparenright}{\kern0pt}\ {\isacharparenleft}{\kern0pt}{\isasymlambda}{\isacharunderscore}{\kern0pt}\ {\isacharunderscore}{\kern0pt}{\isachardot}{\kern0pt}\ {\isacharbrackleft}{\kern0pt}{\isacharbrackright}{\kern0pt}{\isacharparenright}{\kern0pt}{\isacharparenright}{\kern0pt}\ \isavar{{\isasymGamma}}\ {\isacharparenleft}{\kern0pt}\isaconst{trmAcc}\ \isavar{D}\ \isactrlbold {\isasymcdot}\ \isavar{x}{\isacharparenright}{\kern0pt}}%
}%
\SNIP{SIGA-Paper-Statements:thm:sgr-D-to-RI+1-0}{%
\isakeywordONE{thm}\isamarkupfalse%
\ sgr{\isacharunderscore}{\kern0pt}D{\isacharunderscore}{\kern0pt}to{\isacharunderscore}{\kern0pt}RI%
\isanewline%
}%
\SNIP{SIGA-Paper-Statements:thm:sgr-D-to-RI+1-1}{%
\isa{{\isasymlbrakk}\isaconst{sgf{\isacharunderscore}{\kern0pt}ex}\ \isavar{slt}\ \isavar{sR}\ \isavar{E}\ \isavar{ar}\ \isavar{lv}\ \isavar{ante}\ \isavar{k{\isadigit{0}}{\isachardot}{\kern0pt}{\isadigit{0}}}{\isacharsemicolon}{\kern0pt}\ \isaconst{Syntax{\isacharunderscore}{\kern0pt}Term{\isachardot}{\kern0pt}closed}\ \isavar{D}{\isacharsemicolon}{\kern0pt}\ \isaconst{wft}\ \isavar{D}{\isacharsemicolon}{\kern0pt}\ {\isasymAnd}\isabound{{\isasymDelta}}\ \isabound{x}\ \isabound{y}{\isachardot}{\kern0pt}\ {\isasymlbrakk}\isaconst{prf{\isacharunderscore}{\kern0pt}derives{\isachardot}{\kern0pt}entails}\ {\isacharparenleft}{\kern0pt}\isaconst{sri{\isacharunderscore}{\kern0pt}host{\isachardot}{\kern0pt}sri{\isacharunderscore}{\kern0pt}derives}\ \isavar{E}\ \isavar{ar}\ \isavar{ante}\ {\isacharparenleft}{\kern0pt}\isaconst{sri{\isacharunderscore}{\kern0pt}tab{\isachardot}{\kern0pt}sgf{\isacharunderscore}{\kern0pt}gfix}\ \isavar{E}\ \isavar{ar}{\isacharparenright}{\kern0pt}\ {\isacharparenleft}{\kern0pt}{\isasymlambda}{\isacharunderscore}{\kern0pt}\ {\isacharunderscore}{\kern0pt}{\isachardot}{\kern0pt}\ {\isacharbrackleft}{\kern0pt}{\isacharbrackright}{\kern0pt}{\isacharparenright}{\kern0pt}{\isacharparenright}{\kern0pt}\ \isabound{{\isasymDelta}}\ {\isacharparenleft}{\kern0pt}\isabound{x}\ \isactrlbold N{\isacharparenright}{\kern0pt}{\isacharsemicolon}{\kern0pt}\ \isaconst{prf{\isacharunderscore}{\kern0pt}derives{\isachardot}{\kern0pt}entails}\ {\isacharparenleft}{\kern0pt}\isaconst{sri{\isacharunderscore}{\kern0pt}host{\isachardot}{\kern0pt}sri{\isacharunderscore}{\kern0pt}derives}\ \isavar{E}\ \isavar{ar}\ \isavar{ante}\ {\isacharparenleft}{\kern0pt}\isaconst{sri{\isacharunderscore}{\kern0pt}tab{\isachardot}{\kern0pt}sgf{\isacharunderscore}{\kern0pt}gfix}\ \isavar{E}\ \isavar{ar}{\isacharparenright}{\kern0pt}\ {\isacharparenleft}{\kern0pt}{\isasymlambda}{\isacharunderscore}{\kern0pt}\ {\isacharunderscore}{\kern0pt}{\isachardot}{\kern0pt}\ {\isacharbrackleft}{\kern0pt}{\isacharbrackright}{\kern0pt}{\isacharparenright}{\kern0pt}{\isacharparenright}{\kern0pt}\ \isabound{{\isasymDelta}}\ {\isacharparenleft}{\kern0pt}\isabound{y}\ \isactrlbold N{\isacharparenright}{\kern0pt}{\isacharsemicolon}{\kern0pt}\ \isaconst{prf{\isacharunderscore}{\kern0pt}derives{\isachardot}{\kern0pt}entails}\ {\isacharparenleft}{\kern0pt}\isaconst{sri{\isacharunderscore}{\kern0pt}host{\isachardot}{\kern0pt}sri{\isacharunderscore}{\kern0pt}derives}\ \isavar{E}\ \isavar{ar}\ \isavar{ante}\ {\isacharparenleft}{\kern0pt}\isaconst{sri{\isacharunderscore}{\kern0pt}tab{\isachardot}{\kern0pt}sgf{\isacharunderscore}{\kern0pt}gfix}\ \isavar{E}\ \isavar{ar}{\isacharparenright}{\kern0pt}\ {\isacharparenleft}{\kern0pt}{\isasymlambda}{\isacharunderscore}{\kern0pt}\ {\isacharunderscore}{\kern0pt}{\isachardot}{\kern0pt}\ {\isacharbrackleft}{\kern0pt}{\isacharbrackright}{\kern0pt}{\isacharparenright}{\kern0pt}{\isacharparenright}{\kern0pt}\ \isabound{{\isasymDelta}}\ {\isacharparenleft}{\kern0pt}\isavar{ante}\ \isavar{k{\isadigit{0}}{\isachardot}{\kern0pt}{\isadigit{0}}}\ {\isacharbrackleft}{\kern0pt}\isabound{x}{\isacharcomma}{\kern0pt}\ \isabound{y}{\isacharbrackright}{\kern0pt}{\isacharparenright}{\kern0pt}{\isasymrbrakk}\ {\isasymLongrightarrow}\ \isaconst{prf{\isacharunderscore}{\kern0pt}derives{\isachardot}{\kern0pt}entails}\ {\isacharparenleft}{\kern0pt}\isaconst{sri{\isacharunderscore}{\kern0pt}host{\isachardot}{\kern0pt}sri{\isacharunderscore}{\kern0pt}derives}\ \isavar{E}\ \isavar{ar}\ \isavar{ante}\ {\isacharparenleft}{\kern0pt}\isaconst{sri{\isacharunderscore}{\kern0pt}tab{\isachardot}{\kern0pt}sgf{\isacharunderscore}{\kern0pt}gfix}\ \isavar{E}\ \isavar{ar}{\isacharparenright}{\kern0pt}\ {\isacharparenleft}{\kern0pt}{\isasymlambda}{\isacharunderscore}{\kern0pt}\ {\isacharunderscore}{\kern0pt}{\isachardot}{\kern0pt}\ {\isacharbrackleft}{\kern0pt}{\isacharbrackright}{\kern0pt}{\isacharparenright}{\kern0pt}{\isacharparenright}{\kern0pt}\ \isabound{{\isasymDelta}}\ {\isacharparenleft}{\kern0pt}\isavar{D}\ \isactrlbold {\isasymcdot}\ \isabound{y}\ \isactrlbold {\isasymcdot}\ \isabound{x}{\isacharparenright}{\kern0pt}{\isacharsemicolon}{\kern0pt}\ \isaconst{wfcW}\ {\isacharparenleft}{\kern0pt}\isaconst{wftx}\ \isavar{E}{\isacharparenright}{\kern0pt}\ \isavar{{\isasymGamma}}{\isacharsemicolon}{\kern0pt}\ \isaconst{prf{\isacharunderscore}{\kern0pt}derives{\isachardot}{\kern0pt}entails}\ {\isacharparenleft}{\kern0pt}\isaconst{sri{\isacharunderscore}{\kern0pt}host{\isachardot}{\kern0pt}sri{\isacharunderscore}{\kern0pt}derives}\ \isavar{E}\ \isavar{ar}\ \isavar{ante}\ {\isacharparenleft}{\kern0pt}\isaconst{sri{\isacharunderscore}{\kern0pt}tab{\isachardot}{\kern0pt}sgf{\isacharunderscore}{\kern0pt}gfix}\ \isavar{E}\ \isavar{ar}{\isacharparenright}{\kern0pt}\ {\isacharparenleft}{\kern0pt}{\isasymlambda}{\isacharunderscore}{\kern0pt}\ {\isacharunderscore}{\kern0pt}{\isachardot}{\kern0pt}\ {\isacharbrackleft}{\kern0pt}{\isacharbrackright}{\kern0pt}{\isacharparenright}{\kern0pt}{\isacharparenright}{\kern0pt}\ \isavar{{\isasymGamma}}\ {\isacharparenleft}{\kern0pt}\isaconst{trmAcc}\ \isavar{D}\ \isactrlbold {\isasymcdot}\ \isavar{x}{\isacharparenright}{\kern0pt}{\isacharsemicolon}{\kern0pt}\ \isaconst{prf{\isacharunderscore}{\kern0pt}derives{\isachardot}{\kern0pt}entails}\ {\isacharparenleft}{\kern0pt}\isaconst{sri{\isacharunderscore}{\kern0pt}host{\isachardot}{\kern0pt}sri{\isacharunderscore}{\kern0pt}derives}\ \isavar{E}\ \isavar{ar}\ \isavar{ante}\ {\isacharparenleft}{\kern0pt}\isaconst{sri{\isacharunderscore}{\kern0pt}tab{\isachardot}{\kern0pt}sgf{\isacharunderscore}{\kern0pt}gfix}\ \isavar{E}\ \isavar{ar}{\isacharparenright}{\kern0pt}\ {\isacharparenleft}{\kern0pt}{\isasymlambda}{\isacharunderscore}{\kern0pt}\ {\isacharunderscore}{\kern0pt}{\isachardot}{\kern0pt}\ {\isacharbrackleft}{\kern0pt}{\isacharbrackright}{\kern0pt}{\isacharparenright}{\kern0pt}{\isacharparenright}{\kern0pt}\ \isavar{{\isasymGamma}}\ {\isacharparenleft}{\kern0pt}\isavar{x}\ \isactrlbold N{\isacharparenright}{\kern0pt}{\isasymrbrakk}\ {\isasymLongrightarrow}\ \isaconst{prf{\isacharunderscore}{\kern0pt}derives{\isachardot}{\kern0pt}entails}\ {\isacharparenleft}{\kern0pt}\isaconst{sri{\isacharunderscore}{\kern0pt}host{\isachardot}{\kern0pt}sri{\isacharunderscore}{\kern0pt}derives}\ \isavar{E}\ \isavar{ar}\ \isavar{ante}\ {\isacharparenleft}{\kern0pt}\isaconst{sri{\isacharunderscore}{\kern0pt}tab{\isachardot}{\kern0pt}sgf{\isacharunderscore}{\kern0pt}gfix}\ \isavar{E}\ \isavar{ar}{\isacharparenright}{\kern0pt}\ {\isacharparenleft}{\kern0pt}{\isasymlambda}{\isacharunderscore}{\kern0pt}\ {\isacharunderscore}{\kern0pt}{\isachardot}{\kern0pt}\ {\isacharbrackleft}{\kern0pt}{\isacharbrackright}{\kern0pt}{\isacharparenright}{\kern0pt}{\isacharparenright}{\kern0pt}\ \isavar{{\isasymGamma}}\ {\isacharparenleft}{\kern0pt}\isaconst{sgf{\isacharunderscore}{\kern0pt}Gfix}\ {\isacharparenleft}{\kern0pt}\isaconst{sgf{\isacharunderscore}{\kern0pt}ex{\isachardot}{\kern0pt}sgf{\isacharunderscore}{\kern0pt}accPhi}\ \isavar{k{\isadigit{0}}{\isachardot}{\kern0pt}{\isadigit{0}}}{\isacharparenright}{\kern0pt}\ \isactrlbold {\isasymcdot}\ \isavar{x}{\isacharparenright}{\kern0pt}}%
}%
\SNIP{SIGA-Paper-Statements:context:sgf-host+2-0}{%
\isakeywordONE{context}\isamarkupfalse%
\ sgf{\isacharunderscore}{\kern0pt}host%
}%
\SNIP{SIGA-Paper-Statements:thm:sgcw-lit-of-accT+1-0}{%
\isakeywordONE{thm}\isamarkupfalse%
\ sgcw{\isacharunderscore}{\kern0pt}lit{\isacharunderscore}{\kern0pt}of{\isacharunderscore}{\kern0pt}accT%
\isanewline%
}%
\SNIP{SIGA-Paper-Statements:thm:sgcw-lit-of-accT+1-1}{%
\isa{{\isasymlbrakk}\isaconst{sgf{\isacharunderscore}{\kern0pt}host}\ \isavar{slt}\ \isavar{sR}\ \isavar{E}\ \isavar{ar}\ \isavar{lv}\ \isavar{ante}{\isacharsemicolon}{\kern0pt}\ \isaconst{prf{\isacharunderscore}{\kern0pt}derives{\isachardot}{\kern0pt}entails}\ {\isacharparenleft}{\kern0pt}\isaconst{sri{\isacharunderscore}{\kern0pt}host{\isachardot}{\kern0pt}sri{\isacharunderscore}{\kern0pt}derives}\ \isavar{E}\ \isavar{ar}\ \isavar{ante}\ {\isacharparenleft}{\kern0pt}\isaconst{sri{\isacharunderscore}{\kern0pt}tab{\isachardot}{\kern0pt}sgf{\isacharunderscore}{\kern0pt}gfix}\ \isavar{E}\ \isavar{ar}{\isacharparenright}{\kern0pt}\ \isavar{bnd}{\isacharparenright}{\kern0pt}\ {\isasymemptyset}\ {\isacharparenleft}{\kern0pt}\isactrlbold A\ \isactrlbold {\isasymcdot}\ {\isacharparenleft}{\kern0pt}\isactrlbold {\isasymlambda}\isaconst{sri{\isacharunderscore}{\kern0pt}acc}\ {\isacharparenleft}{\kern0pt}\isaconst{pkR}\ {\isacharparenleft}{\kern0pt}\isaconst{pjLtIdx}\ \isaconst{otqVIdx}\ \isaconst{otq{\isadigit{3}}Idx}{\isacharparenright}{\kern0pt}{\isacharparenright}{\kern0pt}\ \isactrlbold {\isasymcdot}\ \isactrlbold v\isactrlsub {\isadigit{0}}{\isacharparenright}{\kern0pt}{\isacharparenright}{\kern0pt}{\isasymrbrakk}\ {\isasymLongrightarrow}\ \isaconst{prf{\isacharunderscore}{\kern0pt}derives{\isachardot}{\kern0pt}entails}\ {\isacharparenleft}{\kern0pt}\isaconst{sri{\isacharunderscore}{\kern0pt}host{\isachardot}{\kern0pt}sri{\isacharunderscore}{\kern0pt}derives}\ \isavar{E}\ \isavar{ar}\ \isavar{ante}\ {\isacharparenleft}{\kern0pt}\isaconst{sri{\isacharunderscore}{\kern0pt}tab{\isachardot}{\kern0pt}sgf{\isacharunderscore}{\kern0pt}gfix}\ \isavar{E}\ \isavar{ar}{\isacharparenright}{\kern0pt}\ \isavar{bnd}{\isacharparenright}{\kern0pt}\ {\isasymemptyset}\ \isaconst{sgcWLit}}%
}%
\SNIP{SIGA-Paper-Statements:context:sri-sound-0}{%
\isakeywordONE{context}\isamarkupfalse%
\ sri{\isacharunderscore}{\kern0pt}sound%
}%
\SNIP{SIGA-Paper-Statements:thm:sri-prf-sound-0}{%
\isakeywordONE{thm}\isamarkupfalse%
\ sri{\isacharunderscore}{\kern0pt}prf{\isacharunderscore}{\kern0pt}sound%
\isanewline%
}%
\SNIP{SIGA-Paper-Statements:thm:sri-prf-sound-1}{%
\isa{{\isasymlbrakk}\isaconst{kS{\isachardot}{\kern0pt}valid}\ \isavar{P}{\isacharsemicolon}{\kern0pt}\ \isavar{P}\ {\isasymC}{\isasymlbrakk}\isavar{H}\ {\isasymturnstile}\ \isavar{c}{\isasymrbrakk}{\isacharsemicolon}{\kern0pt}\ \isaconst{wfcW}\ {\isacharparenleft}{\kern0pt}\isaconst{wftx}\ \isafree{E}{\isacharparenright}{\kern0pt}\ \isavar{H}{\isasymrbrakk}\ {\isasymLongrightarrow}\ \isaconst{sri{\isacharunderscore}{\kern0pt}owsjt}\ \isavar{H}\ \isavar{c}}%
}%
\SNIP{SIGA-Paper-Statements:context:sri-host0+2-0}{%
\isakeywordONE{context}\isamarkupfalse%
\ sri{\isacharunderscore}{\kern0pt}host{\isadigit{0}}%
}%
\SNIP{SIGA-Paper-Statements:thm:sri-I-sound-0}{%
\isakeywordONE{thm}\isamarkupfalse%
\ sri{\isacharunderscore}{\kern0pt}I{\isacharunderscore}{\kern0pt}sound%
\isanewline%
}%
\SNIP{SIGA-Paper-Statements:thm:sri-I-sound-1}{%
\isa{{\isasymlbrakk}\isavar{k}\ {\isasymin}\ \isafree{E}{\isacharsemicolon}{\kern0pt}\ \isaconst{length}\ \isavar{ts}\ {\isacharequal}{\kern0pt}\ \isafree{ar}\ \isavar{k}{\isacharsemicolon}{\kern0pt}\ \isaconst{wfcW}\ {\isacharparenleft}{\kern0pt}\isaconst{wftx}\ \isafree{E}{\isacharparenright}{\kern0pt}\ \isavar{{\isasymGamma}}{\isacharsemicolon}{\kern0pt}\ {\isasymforall}\isabound{t}{\isasymin}\isaconst{set}\ \isavar{ts}{\isachardot}{\kern0pt}\ \isavar{{\isasymGamma}}\ {\isasymturnstile}\ \isabound{t}\ \isactrlbold N{\isacharsemicolon}{\kern0pt}\ {\isasymforall}\isabound{t}{\isasymin}\isaconst{set}\ \isavar{ts}{\isachardot}{\kern0pt}\ \isaconst{sri{\isacharunderscore}{\kern0pt}owsjt}\ \isavar{{\isasymGamma}}\ {\isacharparenleft}{\kern0pt}\isabound{t}\ \isactrlbold N{\isacharparenright}{\kern0pt}{\isacharsemicolon}{\kern0pt}\ \isafree{ante}\ \isavar{k}\ \isavar{ts}\ {\isasymtriangleright}\ \isavar{{\isasymGamma}}\ {\isasymturnstile}\ \isavar{b}{\isacharsemicolon}{\kern0pt}\ \isaconst{sri{\isacharunderscore}{\kern0pt}owsjt}\ {\isacharparenleft}{\kern0pt}\isafree{ante}\ \isavar{k}\ \isavar{ts}\ {\isasymtriangleright}\ \isavar{{\isasymGamma}}{\isacharparenright}{\kern0pt}\ \isavar{b}{\isasymrbrakk}\ {\isasymLongrightarrow}\ \isaconst{sri{\isacharunderscore}{\kern0pt}owsjt}\ \isavar{{\isasymGamma}}\ {\isacharparenleft}{\kern0pt}\isaconst{sri{\isacharunderscore}{\kern0pt}F}\ \isavar{k}\ \isavar{ts}\ \isavar{b}{\isacharparenright}{\kern0pt}}%
}%
\SNIP{SIGA-Paper-Statements:context:sri-hostv0+2-0}{%
\isakeywordONE{context}\isamarkupfalse%
\ sri{\isacharunderscore}{\kern0pt}hostv{\isadigit{0}}%
}%
\SNIP{SIGA-Paper-Statements:thm:sri-E-sound-0}{%
\isakeywordONE{thm}\isamarkupfalse%
\ sri{\isacharunderscore}{\kern0pt}E{\isacharunderscore}{\kern0pt}sound%
\isanewline%
}%
\SNIP{SIGA-Paper-Statements:thm:sri-E-sound-1}{%
\isa{{\isasymlbrakk}\isavar{k}\ {\isasymin}\ \isafree{E}{\isacharsemicolon}{\kern0pt}\ \isaconst{length}\ \isavar{ts}\ {\isacharequal}{\kern0pt}\ \isafree{ar}\ \isavar{k}{\isacharsemicolon}{\kern0pt}\ \isavar{{\isasymGamma}}\ {\isasymturnstile}\ \isaconst{sri{\isacharunderscore}{\kern0pt}F}\ \isavar{k}\ \isavar{ts}\ \isavar{b}{\isacharsemicolon}{\kern0pt}\ \isaconst{sri{\isacharunderscore}{\kern0pt}owsjt}\ \isavar{{\isasymGamma}}\ {\isacharparenleft}{\kern0pt}\isaconst{sri{\isacharunderscore}{\kern0pt}F}\ \isavar{k}\ \isavar{ts}\ \isavar{b}{\isacharparenright}{\kern0pt}{\isacharsemicolon}{\kern0pt}\ \isaconst{sri{\isacharunderscore}{\kern0pt}owsjt}\ \isavar{{\isasymGamma}}\ {\isacharparenleft}{\kern0pt}\isafree{ante}\ \isavar{k}\ \isavar{ts}{\isacharparenright}{\kern0pt}{\isasymrbrakk}\ {\isasymLongrightarrow}\ \isaconst{sri{\isacharunderscore}{\kern0pt}owsjt}\ \isavar{{\isasymGamma}}\ \isavar{b}}%
}%
\SNIP{SIGA-Paper-Statements:thm:sri-E-step-0}{%
\isakeywordONE{thm}\isamarkupfalse%
\ sri{\isacharunderscore}{\kern0pt}E{\isacharunderscore}{\kern0pt}step%
\isanewline%
}%
\SNIP{SIGA-Paper-Statements:thm:sri-E-step-1}{%
\isa{{\isasymlbrakk}\isaconst{kS{\isachardot}{\kern0pt}valid}\ \isavar{P{\isacharprime}{\kern0pt}}{\isacharsemicolon}{\kern0pt}\ \isaconst{sri{\isacharunderscore}{\kern0pt}E}\ \isavar{P{\isacharprime}{\kern0pt}}\ \isavar{H}\ \isavar{c}{\isacharsemicolon}{\kern0pt}\ {\isasymAnd}\isabound{H}\ \isabound{c}{\isachardot}{\kern0pt}\ {\isasymlbrakk}\isavar{P{\isacharprime}{\kern0pt}}\ {\isasymC}{\isasymlbrakk}\isabound{H}\ {\isasymturnstile}\ \isabound{c}{\isasymrbrakk}{\isacharsemicolon}{\kern0pt}\ \isaconst{wfcW}\ {\isacharparenleft}{\kern0pt}\isaconst{wftx}\ \isafree{E}{\isacharparenright}{\kern0pt}\ \isabound{H}{\isasymrbrakk}\ {\isasymLongrightarrow}\ \isaconst{sri{\isacharunderscore}{\kern0pt}owsjt}\ \isabound{H}\ \isabound{c}{\isacharsemicolon}{\kern0pt}\ \isaconst{wfcW}\ {\isacharparenleft}{\kern0pt}\isaconst{wftx}\ \isafree{E}{\isacharparenright}{\kern0pt}\ \isavar{H}{\isasymrbrakk}\ {\isasymLongrightarrow}\ \isaconst{sri{\isacharunderscore}{\kern0pt}owsjt}\ \isavar{H}\ \isavar{c}}%
}%
\SNIP{SIGA-Paper-Statements:context:sri-hostv-0}{%
\isakeywordONE{context}\isamarkupfalse%
\ sri{\isacharunderscore}{\kern0pt}hostv%
}%
\SNIP{SIGA-Paper-Statements:thm:sri-lvl-down-0}{%
\isakeywordONE{thm}\isamarkupfalse%
\ sri{\isacharunderscore}{\kern0pt}lvl{\isacharunderscore}{\kern0pt}down%
\isanewline%
}%
\SNIP{SIGA-Paper-Statements:thm:sri-lvl-down-1}{%
\isa{{\isasymlbrakk}\isavar{k}\ {\isasymin}\ \isafree{E}{\isacharsemicolon}{\kern0pt}\ \isaconst{length}\ \isavar{ns}\ {\isacharequal}{\kern0pt}\ \isafree{ar}\ \isavar{k}{\isacharsemicolon}{\kern0pt}\ \isaconst{rkT}\ \isavar{s}\ {\isacharparenleft}{\kern0pt}\isafree{ante}\ \isavar{k}\ {\isacharparenleft}{\kern0pt}\isaconst{map}\ \isaconst{trm{\isacharunderscore}{\kern0pt}num}\ \isavar{ns}{\isacharparenright}{\kern0pt}{\isacharparenright}{\kern0pt}\ {\isasymlbrace}\isaconst{True}{\isasymrbrace}{\isasymrbrakk}\ {\isasymLongrightarrow}\ \isaconst{sri{\isacharunderscore}{\kern0pt}L}\ {\isacharparenleft}{\kern0pt}\isafree{lv}\ \isavar{k}{\isacharparenright}{\kern0pt}\ {\isacharparenleft}{\kern0pt}\isafree{ante}\ \isavar{k}\ {\isacharparenleft}{\kern0pt}\isaconst{map}\ \isaconst{trm{\isacharunderscore}{\kern0pt}num}\ \isavar{ns}{\isacharparenright}{\kern0pt}{\isacharparenright}{\kern0pt}}%
}%
\SNIP{SIGA-Paper-Statements:thm:sri-gd-down-0}{%
\isakeywordONE{thm}\isamarkupfalse%
\ sri{\isacharunderscore}{\kern0pt}gd{\isacharunderscore}{\kern0pt}down%
\isanewline%
}%
\SNIP{SIGA-Paper-Statements:thm:sri-gd-down-1}{%
\isa{{\isasymlbrakk}{\isasymAnd}\isabound{j}{\isachardot}{\kern0pt}\ \isafree{lv}\ \isabound{j}\ {\isasymle}\ \isavar{rz}\ {\isasymLongrightarrow}\ \isavar{Kp}\ \isabound{j}{\isacharsemicolon}{\kern0pt}\ {\isasymAnd}\isabound{k}\ \isabound{ns}{\isachardot}{\kern0pt}\ {\isasymlbrakk}\isabound{k}\ {\isasymin}\ \isafree{E}{\isacharsemicolon}{\kern0pt}\ \isaconst{length}\ \isabound{ns}\ {\isacharequal}{\kern0pt}\ \isafree{ar}\ \isabound{k}{\isacharsemicolon}{\kern0pt}\ \isaconst{sri{\isacharunderscore}{\kern0pt}lowN}\ \isavar{rz}\ \isavar{{\isasymbeta}}\ \isabound{k}\ \isabound{ns}{\isacharsemicolon}{\kern0pt}\ \isavar{Llow}\ {\isacharparenleft}{\kern0pt}\isafree{lv}\ \isabound{k}{\isacharparenright}{\kern0pt}\ {\isacharparenleft}{\kern0pt}\isafree{ante}\ \isabound{k}\ {\isacharparenleft}{\kern0pt}\isaconst{map}\ \isaconst{trm{\isacharunderscore}{\kern0pt}num}\ \isabound{ns}{\isacharparenright}{\kern0pt}{\isacharparenright}{\kern0pt}{\isasymrbrakk}\ {\isasymLongrightarrow}\ \isavar{Ltop}\ {\isacharparenleft}{\kern0pt}\isafree{lv}\ \isabound{k}{\isacharparenright}{\kern0pt}\ {\isacharparenleft}{\kern0pt}\isafree{ante}\ \isabound{k}\ {\isacharparenleft}{\kern0pt}\isaconst{map}\ \isaconst{trm{\isacharunderscore}{\kern0pt}num}\ \isabound{ns}{\isacharparenright}{\kern0pt}{\isacharparenright}{\kern0pt}{\isacharsemicolon}{\kern0pt}\ \isaconst{rkh}\ \isavar{Ltop}\ {\isacharparenleft}{\kern0pt}{\isasymlambda}{\isacharunderscore}{\kern0pt}{\isachardot}{\kern0pt}\ \isaconst{True}{\isacharparenright}{\kern0pt}\ \isavar{s}\ \isavar{t}\ \isavar{w}{\isasymrbrakk}\ {\isasymLongrightarrow}\ \isaconst{sri{\isacharunderscore}{\kern0pt}gd}\ \isafree{slt}\ \isafree{sR}\ \isafree{E}\ \isafree{lv}\ \isafree{ar}\ \isavar{rz}\ \isavar{{\isasymbeta}}\ {\isacharbraceleft}{\kern0pt}{\isacharbraceright}{\kern0pt}\ {\isacharbraceleft}{\kern0pt}{\isacharbraceright}{\kern0pt}\ \isavar{t}\ {\isasymlongrightarrow}\ {\isacharparenleft}{\kern0pt}{\isasymexists}\isabound{s{\isacharprime}{\kern0pt}}{\isachardot}{\kern0pt}\ \isaconst{rkh}\ \isavar{Llow}\ \isavar{Kp}\ \isabound{s{\isacharprime}{\kern0pt}}\ \isavar{t}\ \isavar{w}{\isacharparenright}{\kern0pt}\ {\isasymand}\ \isaconst{sri{\isacharunderscore}{\kern0pt}gdh}\ \isavar{rz}\ \isavar{{\isasymbeta}}\ \isavar{w}\isasep\isanewline
}%
\SNIP{SIGA-Paper-Statements:thm:sri-gd-down-2}{%
{\isasymlbrakk}{\isasymAnd}\isabound{j}{\isachardot}{\kern0pt}\ \isafree{lv}\ \isabound{j}\ {\isasymle}\ \isavar{rz}\ {\isasymLongrightarrow}\ \isavar{Kp}\ \isabound{j}{\isacharsemicolon}{\kern0pt}\ {\isasymAnd}\isabound{k}\ \isabound{ns}{\isachardot}{\kern0pt}\ {\isasymlbrakk}\isabound{k}\ {\isasymin}\ \isafree{E}{\isacharsemicolon}{\kern0pt}\ \isaconst{length}\ \isabound{ns}\ {\isacharequal}{\kern0pt}\ \isafree{ar}\ \isabound{k}{\isacharsemicolon}{\kern0pt}\ \isaconst{sri{\isacharunderscore}{\kern0pt}lowN}\ \isavar{rz}\ \isavar{{\isasymbeta}}\ \isabound{k}\ \isabound{ns}{\isacharsemicolon}{\kern0pt}\ \isavar{Llow}\ {\isacharparenleft}{\kern0pt}\isafree{lv}\ \isabound{k}{\isacharparenright}{\kern0pt}\ {\isacharparenleft}{\kern0pt}\isafree{ante}\ \isabound{k}\ {\isacharparenleft}{\kern0pt}\isaconst{map}\ \isaconst{trm{\isacharunderscore}{\kern0pt}num}\ \isabound{ns}{\isacharparenright}{\kern0pt}{\isacharparenright}{\kern0pt}{\isasymrbrakk}\ {\isasymLongrightarrow}\ \isavar{Ltop}\ {\isacharparenleft}{\kern0pt}\isafree{lv}\ \isabound{k}{\isacharparenright}{\kern0pt}\ {\isacharparenleft}{\kern0pt}\isafree{ante}\ \isabound{k}\ {\isacharparenleft}{\kern0pt}\isaconst{map}\ \isaconst{trm{\isacharunderscore}{\kern0pt}num}\ \isabound{ns}{\isacharparenright}{\kern0pt}{\isacharparenright}{\kern0pt}{\isacharsemicolon}{\kern0pt}\ \isaconst{rko}\ \isavar{Ltop}\ {\isacharparenleft}{\kern0pt}{\isasymlambda}{\isacharunderscore}{\kern0pt}{\isachardot}{\kern0pt}\ \isaconst{True}{\isacharparenright}{\kern0pt}\ \isavar{s}\ \isavar{t}\ \isavar{r}{\isasymrbrakk}\ {\isasymLongrightarrow}\ \isaconst{sri{\isacharunderscore}{\kern0pt}gd}\ \isafree{slt}\ \isafree{sR}\ \isafree{E}\ \isafree{lv}\ \isafree{ar}\ \isavar{rz}\ \isavar{{\isasymbeta}}\ {\isacharbraceleft}{\kern0pt}{\isacharbraceright}{\kern0pt}\ {\isacharbraceleft}{\kern0pt}{\isacharbraceright}{\kern0pt}\ \isavar{t}\ {\isasymlongrightarrow}\ {\isacharparenleft}{\kern0pt}{\isasymexists}\isabound{s{\isacharprime}{\kern0pt}}{\isachardot}{\kern0pt}\ \isaconst{rko}\ \isavar{Llow}\ \isavar{Kp}\ \isabound{s{\isacharprime}{\kern0pt}}\ \isavar{t}\ \isavar{r}{\isacharparenright}{\kern0pt}}%
}%
\SNIP{SIGA-Paper-Statements:thm:sri-level-down-0}{%
\isakeywordONE{thm}\isamarkupfalse%
\ sri{\isacharunderscore}{\kern0pt}level{\isacharunderscore}{\kern0pt}down%
\isanewline%
}%
\SNIP{SIGA-Paper-Statements:thm:sri-level-down-1}{%
\isa{{\isasymlbrakk}\isaconst{sri{\isacharunderscore}{\kern0pt}okE}\ {\isacharparenleft}{\kern0pt}{\isasymlambda}\isabound{j}{\isachardot}{\kern0pt}\ \isafree{lv}\ \isabound{j}\ {\isacharless}{\kern0pt}\ \isavar{l}{\isacharparenright}{\kern0pt}\ \isavar{{\isasymphi}}{\isacharsemicolon}{\kern0pt}\ \isaconst{rkT}\ \isavar{s}\ \isavar{{\isasymphi}}\ {\isasymlbrace}\isaconst{True}{\isasymrbrace}{\isasymrbrakk}\ {\isasymLongrightarrow}\ \isaconst{sri{\isacharunderscore}{\kern0pt}L}\ \isavar{l}\ \isavar{{\isasymphi}}}%
}%
\SNIP{SIGA-Paper-Statements:thm:sri-acc-conj-0}{%
\isakeywordONE{thm}\isamarkupfalse%
\ sri{\isacharunderscore}{\kern0pt}acc{\isacharunderscore}{\kern0pt}conj%
\isanewline%
}%
\SNIP{SIGA-Paper-Statements:thm:sri-acc-conj-1}{%
\isa{\isaconst{rko}\ \isavar{L}\ \isavar{Kp}\ \isavar{s}\ {\isacharparenleft}{\kern0pt}\isaconst{sri{\isacharunderscore}{\kern0pt}acc}\ {\isacharparenleft}{\kern0pt}\isafree{sR}\ \isavar{r}{\isacharparenright}{\kern0pt}\ \isactrlbold {\isasymcdot}\ {\isacharparenleft}{\kern0pt}\isactrlbold n\isavar{b}{\isacharparenright}{\kern0pt}\ \isactrlbold {\isasymand}\ \isavar{{\isasympsi}}{\isacharparenright}{\kern0pt}\ {\isasymlbrace}\isaconst{True}{\isasymrbrace}\ {\isasymLongrightarrow}\ \isavar{b}\ {\isasymin}\ \isaconst{sri{\isacharunderscore}{\kern0pt}accs}\ \isavar{r}}%
}%
\SNIP{SIGA-Paper-Statements:context:sri-host+5-0}{%
\isakeywordONE{context}\isamarkupfalse%
\ sri{\isacharunderscore}{\kern0pt}host%
}%
\SNIP{SIGA-Paper-Statements:thm:sri-lvl-up-0}{%
\isakeywordONE{thm}\isamarkupfalse%
\ sri{\isacharunderscore}{\kern0pt}lvl{\isacharunderscore}{\kern0pt}up%
\isanewline%
}%
\SNIP{SIGA-Paper-Statements:thm:sri-lvl-up-1}{%
\isa{\isaconst{sri{\isacharunderscore}{\kern0pt}L}\ {\isacharparenleft}{\kern0pt}\isafree{lv}\ \isavar{k}{\isacharparenright}{\kern0pt}\ \isavar{{\isasymphi}}\ {\isasymLongrightarrow}\ {\isasymexists}\isabound{s}{\isachardot}{\kern0pt}\ \isaconst{rkT}\ \isabound{s}\ \isavar{{\isasymphi}}\ {\isasymlbrace}\isaconst{True}{\isasymrbrace}}%
}%
\SNIP{SIGA-Paper-Statements:context:rga+32-0}{%
\isakeywordONE{context}\isamarkupfalse%
\ rga%
}%
\SNIP{SIGA-Paper-Statements:thm:sri-tab-scanI-0}{%
\isakeywordONE{thm}\isamarkupfalse%
\ sri{\isacharunderscore}{\kern0pt}tab{\isacharunderscore}{\kern0pt}scanI%
\isanewline%
}%
\SNIP{SIGA-Paper-Statements:thm:sri-tab-scanI-1}{%
\isa{{\isasymlbrakk}\isaconst{sri{\isacharunderscore}{\kern0pt}ord}\ \isavar{sR}{\isacharsemicolon}{\kern0pt}\ {\isasymAnd}\isabound{k}{\isachardot}{\kern0pt}\ \isabound{k}\ {\isasymin}\ \isavar{E}\ {\isasymLongrightarrow}\ {\isadigit{1}}{\isadigit{0}}\ {\isasymle}\ \isabound{k}{\isacharsemicolon}{\kern0pt}\ {\isasymAnd}\isabound{k}\ \isabound{ts}\ \isabound{{\isasymsigma}}{\isachardot}{\kern0pt}\ {\isasymlbrakk}\isabound{k}\ {\isasymin}\ \isavar{E}{\isacharsemicolon}{\kern0pt}\ \isaconst{length}\ \isabound{ts}\ {\isacharequal}{\kern0pt}\ \isavar{ar}\ \isabound{k}{\isasymrbrakk}\ {\isasymLongrightarrow}\ \isabound{{\isasymsigma}}\ {\isasymdownharpoonleft}\ \isavar{ante}\ \isabound{k}\ \isabound{ts}\ {\isacharequal}{\kern0pt}\ \isavar{ante}\ \isabound{k}\ {\isacharparenleft}{\kern0pt}\isaconst{map}\ {\isacharparenleft}{\kern0pt}{\isacharparenleft}{\kern0pt}{\isasymdownharpoonleft}{\isacharparenright}{\kern0pt}\ \isabound{{\isasymsigma}}{\isacharparenright}{\kern0pt}\ \isabound{ts}{\isacharparenright}{\kern0pt}{\isacharsemicolon}{\kern0pt}\ {\isasymAnd}\isabound{k}\ \isabound{ts}{\isachardot}{\kern0pt}\ {\isasymlbrakk}\isabound{k}\ {\isasymin}\ \isavar{E}{\isacharsemicolon}{\kern0pt}\ \isaconst{length}\ \isabound{ts}\ {\isacharequal}{\kern0pt}\ \isavar{ar}\ \isabound{k}{\isacharsemicolon}{\kern0pt}\ {\isasymforall}\isabound{t}{\isasymin}\isaconst{set}\ \isabound{ts}{\isachardot}{\kern0pt}\ \isaconst{wftx}\ \isavar{E}\ \isabound{t}{\isasymrbrakk}\ {\isasymLongrightarrow}\ \isaconst{wftx}\ \isavar{E}\ {\isacharparenleft}{\kern0pt}\isavar{ante}\ \isabound{k}\ \isabound{ts}{\isacharparenright}{\kern0pt}{\isacharsemicolon}{\kern0pt}\ {\isasymAnd}\isabound{k}\ \isabound{ts}{\isachardot}{\kern0pt}\ {\isasymlbrakk}\isabound{k}\ {\isasymin}\ \isavar{E}{\isacharsemicolon}{\kern0pt}\ \isaconst{length}\ \isabound{ts}\ {\isacharequal}{\kern0pt}\ \isavar{ar}\ \isabound{k}{\isacharsemicolon}{\kern0pt}\ {\isasymforall}\isabound{t}{\isasymin}\isaconst{set}\ \isabound{ts}{\isachardot}{\kern0pt}\ \isaconst{sri{\isacharunderscore}{\kern0pt}ok}\ \isavar{E}\ {\isacharparenleft}{\kern0pt}{\isasymlambda}\isabound{j}{\isachardot}{\kern0pt}\ \isavar{lv}\ \isabound{j}\ {\isacharless}{\kern0pt}\ \isavar{lv}\ \isabound{k}{\isacharparenright}{\kern0pt}\ \isabound{t}{\isasymrbrakk}\ {\isasymLongrightarrow}\ \isaconst{sri{\isacharunderscore}{\kern0pt}ok}\ \isavar{E}\ {\isacharparenleft}{\kern0pt}{\isasymlambda}\isabound{j}{\isachardot}{\kern0pt}\ \isavar{lv}\ \isabound{j}\ {\isacharless}{\kern0pt}\ \isavar{lv}\ \isabound{k}{\isacharparenright}{\kern0pt}\ {\isacharparenleft}{\kern0pt}\isavar{ante}\ \isabound{k}\ \isabound{ts}{\isacharparenright}{\kern0pt}{\isasymrbrakk}\ {\isasymLongrightarrow}\ \isaconst{sri{\isacharunderscore}{\kern0pt}tab}\ \isavar{slt}\ \isavar{sR}\ \isavar{E}\ \isavar{ar}\ \isavar{lv}\ \isavar{ante}}%
}%
\SNIP{SIGA-Paper-Statements:context:rga+33-0}{%
\isakeywordONE{context}\isamarkupfalse%
\ rga%
}%
\SNIP{SIGA-Paper-Statements:thm:sgf-pred-tab-0}{%
\isakeywordONE{thm}\isamarkupfalse%
\ sgf{\isacharunderscore}{\kern0pt}pred{\isacharunderscore}{\kern0pt}tab%
\isanewline%
}%
\SNIP{SIGA-Paper-Statements:thm:sgf-pred-tab-1}{%
\isa{\isaconst{sri{\isacharunderscore}{\kern0pt}ord}\ \isavar{sR}\ {\isasymLongrightarrow}\ \isaconst{sri{\isacharunderscore}{\kern0pt}tab}\ \isavar{slt}\ \isavar{sR}\ {\isacharbraceleft}{\kern0pt}{\isadigit{1}}{\isadigit{0}}{\isacharbraceright}{\kern0pt}\ {\isacharparenleft}{\kern0pt}{\isasymlambda}{\isacharunderscore}{\kern0pt}{\isachardot}{\kern0pt}\ {\isadigit{2}}{\isacharparenright}{\kern0pt}\ {\isacharparenleft}{\kern0pt}{\isasymlambda}{\isacharunderscore}{\kern0pt}{\isachardot}{\kern0pt}\ {\isadigit{0}}{\isacharparenright}{\kern0pt}\ \isaconst{sgf{\isacharunderscore}{\kern0pt}pred{\isacharunderscore}{\kern0pt}ante}}%
}%
\SNIP{SIGA-Paper-Statements:thm:sgf-pred-0}{%
\isakeywordONE{thm}\isamarkupfalse%
\ sgf{\isacharunderscore}{\kern0pt}pred%
\isanewline%
}%
\SNIP{SIGA-Paper-Statements:thm:sgf-pred-1}{%
\isa{\isaconst{sgf{\isacharunderscore}{\kern0pt}ex}\ \isaconst{sri{\isacharunderscore}{\kern0pt}nlt}\ \isaconst{sri{\isacharunderscore}{\kern0pt}nR}\ {\isacharbraceleft}{\kern0pt}{\isadigit{1}}{\isadigit{0}}{\isacharbraceright}{\kern0pt}\ {\isacharparenleft}{\kern0pt}{\isasymlambda}{\isacharunderscore}{\kern0pt}{\isachardot}{\kern0pt}\ {\isadigit{2}}{\isacharparenright}{\kern0pt}\ {\isacharparenleft}{\kern0pt}{\isasymlambda}{\isacharunderscore}{\kern0pt}{\isachardot}{\kern0pt}\ {\isadigit{0}}{\isacharparenright}{\kern0pt}\ \isaconst{sgf{\isacharunderscore}{\kern0pt}pred{\isacharunderscore}{\kern0pt}ante}\ {\isadigit{1}}{\isadigit{0}}}%
}%
\SNIP{SIGA-Paper-Statements:thm:sgfpred-W-all-0}{%
\isakeywordONE{thm}\isamarkupfalse%
\ sgfpred{\isacharunderscore}{\kern0pt}W{\isacharunderscore}{\kern0pt}all%
\isanewline%
}%
\SNIP{SIGA-Paper-Statements:thm:sgfpred-W-all-1}{%
\isa{\isaconst{prf{\isacharunderscore}{\kern0pt}derives{\isachardot}{\kern0pt}entails}\ {\isacharparenleft}{\kern0pt}\isaconst{sri{\isacharunderscore}{\kern0pt}host{\isachardot}{\kern0pt}sri{\isacharunderscore}{\kern0pt}derives}\ {\isacharbraceleft}{\kern0pt}{\isadigit{1}}{\isadigit{0}}{\isacharbraceright}{\kern0pt}\ {\isacharparenleft}{\kern0pt}{\isasymlambda}{\isacharunderscore}{\kern0pt}{\isachardot}{\kern0pt}\ {\isadigit{2}}{\isacharparenright}{\kern0pt}\ \isaconst{sgf{\isacharunderscore}{\kern0pt}pred{\isacharunderscore}{\kern0pt}ante}\ {\isacharparenleft}{\kern0pt}\isaconst{sri{\isacharunderscore}{\kern0pt}tab{\isachardot}{\kern0pt}sgf{\isacharunderscore}{\kern0pt}gfix}\ {\isacharbraceleft}{\kern0pt}{\isadigit{1}}{\isadigit{0}}{\isacharbraceright}{\kern0pt}\ {\isacharparenleft}{\kern0pt}{\isasymlambda}{\isacharunderscore}{\kern0pt}{\isachardot}{\kern0pt}\ {\isadigit{2}}{\isacharparenright}{\kern0pt}{\isacharparenright}{\kern0pt}\ {\isacharparenleft}{\kern0pt}{\isasymlambda}{\isacharunderscore}{\kern0pt}\ {\isacharunderscore}{\kern0pt}{\isachardot}{\kern0pt}\ {\isacharbrackleft}{\kern0pt}{\isacharbrackright}{\kern0pt}{\isacharparenright}{\kern0pt}{\isacharparenright}{\kern0pt}\ {\isasymemptyset}\ {\isacharparenleft}{\kern0pt}\isactrlbold A\ \isactrlbold {\isasymcdot}\ {\isacharparenleft}{\kern0pt}\isactrlbold {\isasymlambda}\isaconst{sgf{\isacharunderscore}{\kern0pt}Gfix}\ {\isacharparenleft}{\kern0pt}\isaconst{sgf{\isacharunderscore}{\kern0pt}ex{\isachardot}{\kern0pt}sgf{\isacharunderscore}{\kern0pt}accPhi}\ {\isadigit{1}}{\isadigit{0}}{\isacharparenright}{\kern0pt}\ \isactrlbold {\isasymcdot}\ \isactrlbold v\isactrlsub {\isadigit{0}}{\isacharparenright}{\kern0pt}{\isacharparenright}{\kern0pt}}%
}%
\SNIP{SIGA-Paper-Statements:thm:sgfpred-no-self-succ-0}{%
\isakeywordONE{thm}\isamarkupfalse%
\ sgfpred{\isacharunderscore}{\kern0pt}no{\isacharunderscore}{\kern0pt}self{\isacharunderscore}{\kern0pt}succ%
\isanewline%
}%
\SNIP{SIGA-Paper-Statements:thm:sgfpred-no-self-succ-1}{%
\isa{\isaconst{prf{\isacharunderscore}{\kern0pt}derives{\isachardot}{\kern0pt}entails}\ {\isacharparenleft}{\kern0pt}\isaconst{sri{\isacharunderscore}{\kern0pt}host{\isachardot}{\kern0pt}sri{\isacharunderscore}{\kern0pt}derives}\ {\isacharbraceleft}{\kern0pt}{\isadigit{1}}{\isadigit{0}}{\isacharbraceright}{\kern0pt}\ {\isacharparenleft}{\kern0pt}{\isasymlambda}{\isacharunderscore}{\kern0pt}{\isachardot}{\kern0pt}\ {\isadigit{2}}{\isacharparenright}{\kern0pt}\ \isaconst{sgf{\isacharunderscore}{\kern0pt}pred{\isacharunderscore}{\kern0pt}ante}\ {\isacharparenleft}{\kern0pt}\isaconst{sri{\isacharunderscore}{\kern0pt}tab{\isachardot}{\kern0pt}sgf{\isacharunderscore}{\kern0pt}gfix}\ {\isacharbraceleft}{\kern0pt}{\isadigit{1}}{\isadigit{0}}{\isacharbraceright}{\kern0pt}\ {\isacharparenleft}{\kern0pt}{\isasymlambda}{\isacharunderscore}{\kern0pt}{\isachardot}{\kern0pt}\ {\isadigit{2}}{\isacharparenright}{\kern0pt}{\isacharparenright}{\kern0pt}\ {\isacharparenleft}{\kern0pt}{\isasymlambda}{\isacharunderscore}{\kern0pt}\ {\isacharunderscore}{\kern0pt}{\isachardot}{\kern0pt}\ {\isacharbrackleft}{\kern0pt}{\isacharbrackright}{\kern0pt}{\isacharparenright}{\kern0pt}{\isacharparenright}{\kern0pt}\ {\isasymemptyset}\ {\isacharparenleft}{\kern0pt}\isactrlbold A\ \isactrlbold {\isasymcdot}\ {\isacharparenleft}{\kern0pt}\isactrlbold {\isasymlambda}{\isacharparenleft}{\kern0pt}\isactrlbold {\isasymnot}\isactrlbold v\isactrlsub {\isadigit{0}}\ \isactrlbold {\isacharequal}{\kern0pt}\ \isactrlbold S\ \isactrlbold v\isactrlsub {\isadigit{0}}{\isacharparenright}{\kern0pt}{\isacharparenright}{\kern0pt}{\isacharparenright}{\kern0pt}}%
}%
\SNIP{SIGA-Paper-Statements:thm:sgv-posP-iff-0}{%
\isakeywordONE{thm}\isamarkupfalse%
\ sgv{\isacharunderscore}{\kern0pt}posP{\isacharunderscore}{\kern0pt}iff%
\isanewline%
}%
\SNIP{SIGA-Paper-Statements:thm:sgv-posP-iff-1}{%
\isa{\isaconst{posP}\ \isavar{k}\ \isavar{t}\ {\isacharequal}{\kern0pt}\ \isaconst{sgf{\isacharunderscore}{\kern0pt}iga{\isacharunderscore}{\kern0pt}pos}\ \isavar{k}\ \isavar{t}}%
}%
\SNIP{SIGA-Paper-Statements:thm:sgv-T1-wf-vOp-0}{%
\isakeywordONE{thm}\isamarkupfalse%
\ sgv{\isacharunderscore}{\kern0pt}T{\isadigit{1}}{\isacharunderscore}{\kern0pt}wf{\isacharunderscore}{\kern0pt}vOp%
\isanewline%
}%
\SNIP{SIGA-Paper-Statements:thm:sgv-T1-wf-vOp-1}{%
\isa{\isaconst{wf{\isacharunderscore}{\kern0pt}on}\ \isactrlbold {\isasymnat}\ {\isacharparenleft}{\kern0pt}\isaconst{accRelN}\ \isaconst{vOp}{\isacharparenright}{\kern0pt}}%
}%
\SNIP{SIGA-Paper-Statements:thm:sgcw-WF-of-acc-0}{%
\isakeywordONE{thm}\isamarkupfalse%
\ sgcw{\isacharunderscore}{\kern0pt}WF{\isacharunderscore}{\kern0pt}of{\isacharunderscore}{\kern0pt}acc%
\isanewline%
}%
\SNIP{SIGA-Paper-Statements:thm:sgcw-WF-of-acc-1}{%
\isa{{\isasymlbrakk}\isaconst{wfc}\ \isavar{{\isasymGamma}}{\isacharsemicolon}{\kern0pt}\ \isaconst{Syntax{\isacharunderscore}{\kern0pt}Term{\isachardot}{\kern0pt}closed}\ \isavar{R}{\isacharsemicolon}{\kern0pt}\ \isaconst{wft}\ \isavar{R}{\isacharsemicolon}{\kern0pt}\ \isavar{{\isasymGamma}}\ {\isasymturnstile}\ \isactrlbold A\ \isactrlbold {\isasymcdot}\ {\isacharparenleft}{\kern0pt}\isactrlbold {\isasymlambda}\isaconst{sri{\isacharunderscore}{\kern0pt}acc}\ \isavar{R}\ \isactrlbold {\isasymcdot}\ \isactrlbold v\isactrlsub {\isadigit{0}}{\isacharparenright}{\kern0pt}{\isasymrbrakk}\ {\isasymLongrightarrow}\ \isavar{{\isasymGamma}}\ {\isasymturnstile}\ \isaconst{trmWF}\ \isaconst{trmNatD}\ \isavar{R}}%
}%
\SNIP{SIGA-Paper-Statements:thm:sgq-ordv-0}{%
\isakeywordONE{thm}\isamarkupfalse%
\ sgq{\isacharunderscore}{\kern0pt}ordv%
\isanewline%
}%
\SNIP{SIGA-Paper-Statements:thm:sgq-ordv-1}{%
\isa{\isaconst{sri{\isacharunderscore}{\kern0pt}ordv}\ {\isacharparenleft}{\kern0pt}{\isasymlambda}{\isacharunderscore}{\kern0pt}{\isachardot}{\kern0pt}\ \isaconst{pk{\isacharunderscore}{\kern0pt}lt}\ {\isacharparenleft}{\kern0pt}\isaconst{pjLtIdx}\ \isaconst{otqVIdx}\ \isaconst{otq{\isadigit{3}}Idx}{\isacharparenright}{\kern0pt}{\isacharparenright}{\kern0pt}\ {\isacharparenleft}{\kern0pt}{\isasymlambda}{\isacharunderscore}{\kern0pt}{\isachardot}{\kern0pt}\ \isaconst{pkR}\ {\isacharparenleft}{\kern0pt}\isaconst{pjLtIdx}\ \isaconst{otqVIdx}\ \isaconst{otq{\isadigit{3}}Idx}{\isacharparenright}{\kern0pt}{\isacharparenright}{\kern0pt}}%
}%
\SNIP{SIGA-Paper-Statements:context:sgf-ex+2-0}{%
\isakeywordONE{context}\isamarkupfalse%
\ sgf{\isacharunderscore}{\kern0pt}ex%
}%
\SNIP{SIGA-Paper-Statements:thm:sgf-acc-ir-gfix-0}{%
\isakeywordONE{thm}\isamarkupfalse%
\ sgf{\isacharunderscore}{\kern0pt}acc{\isacharunderscore}{\kern0pt}ir{\isacharunderscore}{\kern0pt}gfix%
\isanewline%
}%
\SNIP{SIGA-Paper-Statements:thm:sgf-acc-ir-gfix-1}{%
\isa{{\isasymlbrakk}\isavar{{\isasymGamma}}\ {\isasymturnstile}\ \isaconst{sgf{\isacharunderscore}{\kern0pt}accW}\ \isactrlbold {\isasymcdot}\ \isavar{x}{\isacharsemicolon}{\kern0pt}\ \isaconst{trmVar}\ \isavar{i}\ \isactrlbold N\ {\isasymtriangleright}\ \isaconst{bsub}\ {\isacharparenleft}{\kern0pt}\isaconst{trmVar}\ \isavar{i}{\isacharparenright}{\kern0pt}\ {\isacharparenleft}{\kern0pt}\isaconst{sgf{\isacharunderscore}{\kern0pt}asub}\ {\isacharparenleft}{\kern0pt}\isactrlbold {\isasymlambda}\isavar{c}{\isacharparenright}{\kern0pt}\ \isaconst{sgf{\isacharunderscore}{\kern0pt}accPhi}{\isacharparenright}{\kern0pt}\ {\isasymtriangleright}\ \isavar{{\isasymGamma}}\ {\isasymturnstile}\ \isaconst{bsub}\ {\isacharparenleft}{\kern0pt}\isaconst{trmVar}\ \isavar{i}{\isacharparenright}{\kern0pt}\ \isavar{c}{\isacharsemicolon}{\kern0pt}\ \isavar{{\isasymGamma}}\ {\isasymturnstile}\ \isavar{x}\ \isactrlbold N{\isacharsemicolon}{\kern0pt}\ \isaconst{wftx}\ \isafree{E}\ \isavar{c}{\isacharsemicolon}{\kern0pt}\ {\isasymnot}\ \isaconst{free}\ \isavar{i}\ \isavar{{\isasymGamma}}{\isacharsemicolon}{\kern0pt}\ {\isasymnot}\ \isaconst{free}\ \isavar{i}\ {\isacharparenleft}{\kern0pt}\isactrlbold {\isasymlambda}\isavar{c}{\isacharparenright}{\kern0pt}{\isasymrbrakk}\ {\isasymLongrightarrow}\ \isavar{{\isasymGamma}}\ {\isasymturnstile}\ \isaconst{bsub}\ \isavar{x}\ \isavar{c}}%
}%
\SNIP{SIGA-Paper-Statements:thm:sgf-acc-W-intro-0}{%
\isakeywordONE{thm}\isamarkupfalse%
\ sgf{\isacharunderscore}{\kern0pt}acc{\isacharunderscore}{\kern0pt}W{\isacharunderscore}{\kern0pt}intro%
\isanewline%
}%
\SNIP{SIGA-Paper-Statements:thm:sgf-acc-W-intro-1}{%
\isa{{\isasymlbrakk}\isavar{{\isasymGamma}}\ {\isasymturnstile}\ \isavar{a}\ \isactrlbold N{\isacharsemicolon}{\kern0pt}\ \isaconst{wfcW}\ {\isacharparenleft}{\kern0pt}\isaconst{wftx}\ \isafree{E}{\isacharparenright}{\kern0pt}\ \isavar{{\isasymGamma}}{\isacharsemicolon}{\kern0pt}\ {\isasymAnd}\isabound{i}{\isachardot}{\kern0pt}\ {\isasymnot}\ \isaconst{free}\ \isabound{i}\ \isavar{{\isasymGamma}}\ {\isasymLongrightarrow}\ \isafree{ante}\ \isafree{k{\isadigit{0}}}\ {\isacharbrackleft}{\kern0pt}\isavar{a}{\isacharcomma}{\kern0pt}\ \isaconst{trmVar}\ \isabound{i}{\isacharbrackright}{\kern0pt}\ {\isasymtriangleright}\ \isaconst{trmVar}\ \isabound{i}\ \isactrlbold N\ {\isasymtriangleright}\ \isavar{{\isasymGamma}}\ {\isasymturnstile}\ \isaconst{sgf{\isacharunderscore}{\kern0pt}accW}\ \isactrlbold {\isasymcdot}\ \isaconst{trmVar}\ \isabound{i}{\isasymrbrakk}\ {\isasymLongrightarrow}\ \isavar{{\isasymGamma}}\ {\isasymturnstile}\ \isaconst{sgf{\isacharunderscore}{\kern0pt}accW}\ \isactrlbold {\isasymcdot}\ \isavar{a}}%
}%
\SNIP{SIGA-Paper-Statements:thm:sgf-acc-W-zero-0}{%
\isakeywordONE{thm}\isamarkupfalse%
\ sgf{\isacharunderscore}{\kern0pt}acc{\isacharunderscore}{\kern0pt}W{\isacharunderscore}{\kern0pt}zero%
\isanewline%
}%
\SNIP{SIGA-Paper-Statements:thm:sgf-acc-W-zero-1}{%
\isa{{\isasymlbrakk}{\isasymAnd}\isabound{x}\ \isabound{y}{\isachardot}{\kern0pt}\ \isafree{ante}\ \isafree{k{\isadigit{0}}}\ {\isacharbrackleft}{\kern0pt}\isabound{x}{\isacharcomma}{\kern0pt}\ \isabound{y}{\isacharbrackright}{\kern0pt}\ {\isacharequal}{\kern0pt}\ \isactrlbold S\ \isabound{y}\ \isactrlbold {\isacharequal}{\kern0pt}\ \isabound{x}{\isacharsemicolon}{\kern0pt}\ \isaconst{wfcW}\ {\isacharparenleft}{\kern0pt}\isaconst{wftx}\ \isafree{E}{\isacharparenright}{\kern0pt}\ \isavar{{\isasymGamma}}{\isasymrbrakk}\ {\isasymLongrightarrow}\ \isavar{{\isasymGamma}}\ {\isasymturnstile}\ \isaconst{sgf{\isacharunderscore}{\kern0pt}accW}\ \isactrlbold {\isasymcdot}\ \isactrlbold {\isadigit{0}}}%
}%
\SNIP{SIGA-Paper-Statements:thm:sgf-acc-W-suc-0}{%
\isakeywordONE{thm}\isamarkupfalse%
\ sgf{\isacharunderscore}{\kern0pt}acc{\isacharunderscore}{\kern0pt}W{\isacharunderscore}{\kern0pt}suc%
\isanewline%
}%
\SNIP{SIGA-Paper-Statements:thm:sgf-acc-W-suc-1}{%
\isa{{\isasymlbrakk}{\isasymAnd}\isabound{x}\ \isabound{y}{\isachardot}{\kern0pt}\ \isafree{ante}\ \isafree{k{\isadigit{0}}}\ {\isacharbrackleft}{\kern0pt}\isabound{x}{\isacharcomma}{\kern0pt}\ \isabound{y}{\isacharbrackright}{\kern0pt}\ {\isacharequal}{\kern0pt}\ \isactrlbold S\ \isabound{y}\ \isactrlbold {\isacharequal}{\kern0pt}\ \isabound{x}{\isacharsemicolon}{\kern0pt}\ \isaconst{wfcW}\ {\isacharparenleft}{\kern0pt}\isaconst{wftx}\ \isafree{E}{\isacharparenright}{\kern0pt}\ \isavar{{\isasymGamma}}{\isacharsemicolon}{\kern0pt}\ \isavar{{\isasymGamma}}\ {\isasymturnstile}\ \isavar{a}\ \isactrlbold N{\isacharsemicolon}{\kern0pt}\ \isavar{{\isasymGamma}}\ {\isasymturnstile}\ \isaconst{sgf{\isacharunderscore}{\kern0pt}accW}\ \isactrlbold {\isasymcdot}\ \isavar{a}{\isasymrbrakk}\ {\isasymLongrightarrow}\ \isavar{{\isasymGamma}}\ {\isasymturnstile}\ \isaconst{sgf{\isacharunderscore}{\kern0pt}accW}\ \isactrlbold {\isasymcdot}\ {\isacharparenleft}{\kern0pt}\isactrlbold S\ \isavar{a}{\isacharparenright}{\kern0pt}}%
}%
\SNIP{SIGA-Paper-Statements:thm:sgf-acc-W-all-0}{%
\isakeywordONE{thm}\isamarkupfalse%
\ sgf{\isacharunderscore}{\kern0pt}acc{\isacharunderscore}{\kern0pt}W{\isacharunderscore}{\kern0pt}all%
\isanewline%
}%
\SNIP{SIGA-Paper-Statements:thm:sgf-acc-W-all-1}{%
\isa{{\isacharparenleft}{\kern0pt}{\isasymAnd}\isabound{x}\ \isabound{y}{\isachardot}{\kern0pt}\ \isafree{ante}\ \isafree{k{\isadigit{0}}}\ {\isacharbrackleft}{\kern0pt}\isabound{x}{\isacharcomma}{\kern0pt}\ \isabound{y}{\isacharbrackright}{\kern0pt}\ {\isacharequal}{\kern0pt}\ \isactrlbold S\ \isabound{y}\ \isactrlbold {\isacharequal}{\kern0pt}\ \isabound{x}{\isacharparenright}{\kern0pt}\ {\isasymLongrightarrow}\ {\isasymemptyset}\ {\isasymturnstile}\ \isactrlbold A\ \isactrlbold {\isasymcdot}\ {\isacharparenleft}{\kern0pt}\isactrlbold {\isasymlambda}\isaconst{sgf{\isacharunderscore}{\kern0pt}accW}\ \isactrlbold {\isasymcdot}\ \isactrlbold v\isactrlsub {\isadigit{0}}{\isacharparenright}{\kern0pt}}%
}%
\SNIP{SIGA-Paper-Statements:thm:sgf-acc-TI-0}{%
\isakeywordONE{thm}\isamarkupfalse%
\ sgf{\isacharunderscore}{\kern0pt}acc{\isacharunderscore}{\kern0pt}TI%
\isanewline%
}%
\SNIP{SIGA-Paper-Statements:thm:sgf-acc-TI-1}{%
\isa{{\isasymlbrakk}{\isasymAnd}\isabound{x}\ \isabound{y}{\isachardot}{\kern0pt}\ \isafree{ante}\ \isafree{k{\isadigit{0}}}\ {\isacharbrackleft}{\kern0pt}\isabound{x}{\isacharcomma}{\kern0pt}\ \isabound{y}{\isacharbrackright}{\kern0pt}\ {\isacharequal}{\kern0pt}\ \isactrlbold S\ \isabound{y}\ \isactrlbold {\isacharequal}{\kern0pt}\ \isabound{x}{\isacharsemicolon}{\kern0pt}\ \isaconst{trmVar}\ \isavar{i}\ \isactrlbold N\ {\isasymtriangleright}\ \isaconst{sgf{\isacharunderscore}{\kern0pt}accBd}\ {\isacharparenleft}{\kern0pt}\isaconst{trmVar}\ \isavar{i}{\isacharparenright}{\kern0pt}\ {\isacharparenleft}{\kern0pt}\isactrlbold {\isasymlambda}\isavar{c}{\isacharparenright}{\kern0pt}\ {\isasymtriangleright}\ \isavar{{\isasymGamma}}\ {\isasymturnstile}\ \isaconst{bsub}\ {\isacharparenleft}{\kern0pt}\isaconst{trmVar}\ \isavar{i}{\isacharparenright}{\kern0pt}\ \isavar{c}{\isacharsemicolon}{\kern0pt}\ \isavar{{\isasymGamma}}\ {\isasymturnstile}\ \isavar{x}\ \isactrlbold N{\isacharsemicolon}{\kern0pt}\ \isaconst{wftx}\ \isafree{E}\ \isavar{c}{\isacharsemicolon}{\kern0pt}\ {\isasymnot}\ \isaconst{free}\ \isavar{i}\ \isavar{{\isasymGamma}}{\isacharsemicolon}{\kern0pt}\ {\isasymnot}\ \isaconst{free}\ \isavar{i}\ {\isacharparenleft}{\kern0pt}\isactrlbold {\isasymlambda}\isavar{c}{\isacharparenright}{\kern0pt}{\isasymrbrakk}\ {\isasymLongrightarrow}\ \isavar{{\isasymGamma}}\ {\isasymturnstile}\ \isaconst{bsub}\ \isavar{x}\ \isavar{c}}%
}%
\SNIP{SIGA-Paper-Statements:thm:sgf-acc-C-step-0}{%
\isakeywordONE{thm}\isamarkupfalse%
\ sgf{\isacharunderscore}{\kern0pt}acc{\isacharunderscore}{\kern0pt}C{\isacharunderscore}{\kern0pt}step%
\isanewline%
}%
\SNIP{SIGA-Paper-Statements:thm:sgf-acc-C-step-1}{%
\isa{{\isasymlbrakk}{\isasymAnd}\isabound{x}\ \isabound{y}{\isachardot}{\kern0pt}\ \isafree{ante}\ \isafree{k{\isadigit{0}}}\ {\isacharbrackleft}{\kern0pt}\isabound{x}{\isacharcomma}{\kern0pt}\ \isabound{y}{\isacharbrackright}{\kern0pt}\ {\isacharequal}{\kern0pt}\ \isactrlbold S\ \isabound{y}\ \isactrlbold {\isacharequal}{\kern0pt}\ \isabound{x}{\isacharsemicolon}{\kern0pt}\ \isaconst{wfcW}\ {\isacharparenleft}{\kern0pt}\isaconst{wftx}\ \isafree{E}{\isacharparenright}{\kern0pt}\ \isavar{{\isasymGamma}}{\isasymrbrakk}\ {\isasymLongrightarrow}\ \isaconst{trmVar}\ \isavar{i}\ \isactrlbold N\ {\isasymtriangleright}\ \isaconst{sgf{\isacharunderscore}{\kern0pt}accBd}\ {\isacharparenleft}{\kern0pt}\isaconst{trmVar}\ \isavar{i}{\isacharparenright}{\kern0pt}\ {\isacharparenleft}{\kern0pt}\isactrlbold {\isasymlambda}\isaconst{sgf{\isacharunderscore}{\kern0pt}accC}{\isacharparenright}{\kern0pt}\ {\isasymtriangleright}\ \isavar{{\isasymGamma}}\ {\isasymturnstile}\ \isaconst{bsub}\ {\isacharparenleft}{\kern0pt}\isaconst{trmVar}\ \isavar{i}{\isacharparenright}{\kern0pt}\ \isaconst{sgf{\isacharunderscore}{\kern0pt}accC}}%
}%
\SNIP{SIGA-Paper-Statements:thm:sgf-acc-no-self-succ-0}{%
\isakeywordONE{thm}\isamarkupfalse%
\ sgf{\isacharunderscore}{\kern0pt}acc{\isacharunderscore}{\kern0pt}no{\isacharunderscore}{\kern0pt}self{\isacharunderscore}{\kern0pt}succ%
\isanewline%
}%
\SNIP{SIGA-Paper-Statements:thm:sgf-acc-no-self-succ-1}{%
\isa{{\isacharparenleft}{\kern0pt}{\isasymAnd}\isabound{x}\ \isabound{y}{\isachardot}{\kern0pt}\ \isafree{ante}\ \isafree{k{\isadigit{0}}}\ {\isacharbrackleft}{\kern0pt}\isabound{x}{\isacharcomma}{\kern0pt}\ \isabound{y}{\isacharbrackright}{\kern0pt}\ {\isacharequal}{\kern0pt}\ \isactrlbold S\ \isabound{y}\ \isactrlbold {\isacharequal}{\kern0pt}\ \isabound{x}{\isacharparenright}{\kern0pt}\ {\isasymLongrightarrow}\ {\isasymemptyset}\ {\isasymturnstile}\ \isactrlbold A\ \isactrlbold {\isasymcdot}\ {\isacharparenleft}{\kern0pt}\isactrlbold {\isasymlambda}{\isacharparenleft}{\kern0pt}\isactrlbold {\isasymnot}\isactrlbold v\isactrlsub {\isadigit{0}}\ \isactrlbold {\isacharequal}{\kern0pt}\ \isactrlbold S\ \isactrlbold v\isactrlsub {\isadigit{0}}{\isacharparenright}{\kern0pt}{\isacharparenright}{\kern0pt}}%
}%
\SNIP{SIGA-Paper-Statements:context:sgf-hostG-0}{%
\isakeywordONE{context}\isamarkupfalse%
\ sgf{\isacharunderscore}{\kern0pt}hostG%
}%
\SNIP{SIGA-Paper-Statements:thm:sgv-Lgen-0}{%
\isakeywordONE{thm}\isamarkupfalse%
\ sgv{\isacharunderscore}{\kern0pt}Lgen%
\isanewline%
}%
\SNIP{SIGA-Paper-Statements:thm:sgv-Lgen-1}{%
\isa{{\isasymlbrakk}\isaconst{wfcW}\ {\isacharparenleft}{\kern0pt}\isaconst{wftx}\ \isafree{E}{\isacharparenright}{\kern0pt}\ \isavar{{\isasymGamma}}{\isacharsemicolon}{\kern0pt}\ \isaconst{wft}\ \isavar{c}{\isacharsemicolon}{\kern0pt}\ \isaconst{wft}\ \isavar{d}{\isacharsemicolon}{\kern0pt}\ \isavar{{\isasymGamma}}\ {\isasymturnstile}\ \isavar{c}\ \isactrlbold N{\isacharsemicolon}{\kern0pt}\ \isavar{{\isasymGamma}}\ {\isasymturnstile}\ \isavar{d}\ \isactrlbold N{\isacharsemicolon}{\kern0pt}\ \isavar{{\isasymGamma}}\ {\isasymturnstile}\ \isaconst{vAcc}\ \isactrlbold {\isasymcdot}\ \isavar{d}{\isacharsemicolon}{\kern0pt}\ {\isasymAnd}\isabound{{\isasymDelta}}\ \isabound{c{\isacharprime}{\kern0pt}}\ \isabound{e{\isacharprime}{\kern0pt}}{\isachardot}{\kern0pt}\ {\isasymlbrakk}\isaconst{wfcW}\ {\isacharparenleft}{\kern0pt}\isaconst{wftx}\ \isafree{E}{\isacharparenright}{\kern0pt}\ \isabound{{\isasymDelta}}{\isacharsemicolon}{\kern0pt}\ {\isasymAnd}\isabound{{\isasymphi}}{\isachardot}{\kern0pt}\ \isavar{{\isasymGamma}}\ {\isasymturnstile}\ \isabound{{\isasymphi}}\ {\isasymLongrightarrow}\ \isabound{{\isasymDelta}}\ {\isasymturnstile}\ \isabound{{\isasymphi}}{\isacharsemicolon}{\kern0pt}\ \isaconst{wft}\ \isabound{c{\isacharprime}{\kern0pt}}{\isacharsemicolon}{\kern0pt}\ \isabound{{\isasymDelta}}\ {\isasymturnstile}\ \isabound{c{\isacharprime}{\kern0pt}}\ \isactrlbold N{\isacharsemicolon}{\kern0pt}\ \isabound{{\isasymDelta}}\ {\isasymturnstile}\ \isaconst{vOp}\ \isactrlbold {\isasymcdot}\ \isabound{c{\isacharprime}{\kern0pt}}\ \isactrlbold {\isasymcdot}\ \isavar{c}{\isacharsemicolon}{\kern0pt}\ \isaconst{wft}\ \isabound{e{\isacharprime}{\kern0pt}}{\isacharsemicolon}{\kern0pt}\ \isabound{{\isasymDelta}}\ {\isasymturnstile}\ \isabound{e{\isacharprime}{\kern0pt}}\ \isactrlbold N{\isacharsemicolon}{\kern0pt}\ \isabound{{\isasymDelta}}\ {\isasymturnstile}\ \isaconst{vAcc}\ \isactrlbold {\isasymcdot}\ \isabound{e{\isacharprime}{\kern0pt}}{\isasymrbrakk}\ {\isasymLongrightarrow}\ \isabound{{\isasymDelta}}\ {\isasymturnstile}\ \isaconst{RC}\ \isabound{c{\isacharprime}{\kern0pt}}\ \isabound{e{\isacharprime}{\kern0pt}}{\isasymrbrakk}\ {\isasymLongrightarrow}\ \isavar{{\isasymGamma}}\ {\isasymturnstile}\ \isaconst{RC}\ \isavar{c}\ \isavar{d}}%
}%
\SNIP{SIGA-Paper-Statements:context:sgv-exG+2-0}{%
\isakeywordONE{context}\isamarkupfalse%
\ sgv{\isacharunderscore}{\kern0pt}exG%
}%
\SNIP{SIGA-Paper-Statements:thm:sgv-giv-incl-0}{%
\isakeywordONE{thm}\isamarkupfalse%
\ sgv{\isacharunderscore}{\kern0pt}giv{\isacharunderscore}{\kern0pt}incl%
\isanewline%
}%
\SNIP{SIGA-Paper-Statements:thm:sgv-giv-incl-1}{%
\isa{\isaconst{prf{\isacharunderscore}{\kern0pt}derives{\isachardot}{\kern0pt}entails}\ {\isacharparenleft}{\kern0pt}\isaconst{giv{\isacharunderscore}{\kern0pt}calc{\isachardot}{\kern0pt}givR}\ \isaconst{vOp}{\isacharparenright}{\kern0pt}\ \isavar{{\isasymGamma}}\ \isavar{c}\ {\isasymLongrightarrow}\ \isavar{{\isasymGamma}}\ {\isasymturnstile}\ \isavar{c}}%
}%
\SNIP{SIGA-Paper-Statements:context:sri-tab+5-0}{%
\isakeywordONE{context}\isamarkupfalse%
\ sri{\isacharunderscore}{\kern0pt}tab%
}%
\SNIP{SIGA-Paper-Statements:thm:sdt-decidedW-of-decided-0}{%
\isakeywordONE{thm}\isamarkupfalse%
\ sdt{\isacharunderscore}{\kern0pt}decidedW{\isacharunderscore}{\kern0pt}of{\isacharunderscore}{\kern0pt}decided%
\isanewline%
}%
\SNIP{SIGA-Paper-Statements:thm:sdt-decidedW-of-decided-1}{%
\isa{\isaconst{sdt{\isacharunderscore}{\kern0pt}decided}\ \isavar{ent}\ {\isasymLongrightarrow}\ \isaconst{sdt{\isacharunderscore}{\kern0pt}decidedW}\ \isavar{ent}}%
}%
\SNIP{SIGA-Paper-Statements:context:rga+34-0}{%
\isakeywordONE{context}\isamarkupfalse%
\ rga%
}%
\SNIP{SIGA-Paper-Statements:thm:sds-pred-tab-0}{%
\isakeywordONE{thm}\isamarkupfalse%
\ sds{\isacharunderscore}{\kern0pt}pred{\isacharunderscore}{\kern0pt}tab%
\isanewline%
}%
\SNIP{SIGA-Paper-Statements:thm:sds-pred-tab-1}{%
\isa{\isaconst{sdt{\isacharunderscore}{\kern0pt}tab}\ \isaconst{sri{\isacharunderscore}{\kern0pt}nlt}\ \isaconst{sri{\isacharunderscore}{\kern0pt}nR}\ {\isacharbraceleft}{\kern0pt}{\isadigit{1}}{\isadigit{0}}{\isacharbraceright}{\kern0pt}\ {\isacharparenleft}{\kern0pt}{\isasymlambda}{\isacharunderscore}{\kern0pt}{\isachardot}{\kern0pt}\ {\isadigit{2}}{\isacharparenright}{\kern0pt}\ {\isacharparenleft}{\kern0pt}{\isasymlambda}{\isacharunderscore}{\kern0pt}{\isachardot}{\kern0pt}\ {\isadigit{0}}{\isacharparenright}{\kern0pt}\ \isaconst{sgf{\isacharunderscore}{\kern0pt}pred{\isacharunderscore}{\kern0pt}ante}}%
}%
\SNIP{SIGA-Paper-Statements:thm:sdt-tab-vacc-0}{%
\isakeywordONE{thm}\isamarkupfalse%
\ sdt{\isacharunderscore}{\kern0pt}tab{\isacharunderscore}{\kern0pt}vacc%
\isanewline%
}%
\SNIP{SIGA-Paper-Statements:thm:sdt-tab-vacc-1}{%
\isa{\isaconst{sdt{\isacharunderscore}{\kern0pt}tab}\ \isaconst{sri{\isacharunderscore}{\kern0pt}nlt}\ \isaconst{sri{\isacharunderscore}{\kern0pt}nR}\ {\isacharbraceleft}{\kern0pt}{\isadigit{1}}{\isadigit{0}}{\isacharbraceright}{\kern0pt}\ {\isacharparenleft}{\kern0pt}{\isasymlambda}{\isacharunderscore}{\kern0pt}{\isachardot}{\kern0pt}\ {\isadigit{1}}{\isacharparenright}{\kern0pt}\ {\isacharparenleft}{\kern0pt}{\isasymlambda}{\isacharunderscore}{\kern0pt}{\isachardot}{\kern0pt}\ {\isadigit{0}}{\isacharparenright}{\kern0pt}\ \isaconst{sgv{\isacharunderscore}{\kern0pt}ante}}%
}%
\SNIP{SIGA-Paper-Statements:thm:sdt-tab-c3-0}{%
\isakeywordONE{thm}\isamarkupfalse%
\ sdt{\isacharunderscore}{\kern0pt}tab{\isacharunderscore}{\kern0pt}c{\isadigit{3}}%
\isanewline%
}%
\SNIP{SIGA-Paper-Statements:thm:sdt-tab-c3-1}{%
\isa{\isaconst{sdt{\isacharunderscore}{\kern0pt}tab}\ \isaconst{sri{\isacharunderscore}{\kern0pt}nlt}\ \isaconst{sri{\isacharunderscore}{\kern0pt}nR}\ {\isacharbraceleft}{\kern0pt}{\isadigit{1}}{\isadigit{0}}{\isacharcomma}{\kern0pt}\ {\isadigit{1}}{\isadigit{1}}{\isacharbraceright}{\kern0pt}\ \isaconst{c{\isadigit{3}}{\isacharunderscore}{\kern0pt}ar}\ {\isacharparenleft}{\kern0pt}{\isasymlambda}{\isacharunderscore}{\kern0pt}{\isachardot}{\kern0pt}\ {\isadigit{0}}{\isacharparenright}{\kern0pt}\ \isaconst{c{\isadigit{3}}{\isacharunderscore}{\kern0pt}ante}}%
}%
\SNIP{SIGA-Paper-Statements:thm:sds-pred-decided-iga-0}{%
\isakeywordONE{thm}\isamarkupfalse%
\ sds{\isacharunderscore}{\kern0pt}pred{\isacharunderscore}{\kern0pt}decided{\isacharunderscore}{\kern0pt}iga%
\isanewline%
}%
\SNIP{SIGA-Paper-Statements:thm:sds-pred-decided-iga-1}{%
\isa{\isaconst{sri{\isacharunderscore}{\kern0pt}tab{\isachardot}{\kern0pt}sdt{\isacharunderscore}{\kern0pt}decided}\ {\isacharbraceleft}{\kern0pt}{\isadigit{1}}{\isadigit{0}}{\isacharbraceright}{\kern0pt}\ {\isacharparenleft}{\kern0pt}{\isasymlambda}{\isacharunderscore}{\kern0pt}{\isachardot}{\kern0pt}\ {\isadigit{2}}{\isacharparenright}{\kern0pt}\ \isaconst{sgf{\isacharunderscore}{\kern0pt}pred{\isacharunderscore}{\kern0pt}ante}\ {\isacharparenleft}{\kern0pt}\isaconst{prf{\isacharunderscore}{\kern0pt}derives{\isachardot}{\kern0pt}entails}\ \isaconst{gi{\isachardot}{\kern0pt}derives}{\isacharparenright}{\kern0pt}}%
}%
\SNIP{SIGA-Paper-Statements:thm:sdt-tab-tiny-0}{%
\isakeywordONE{thm}\isamarkupfalse%
\ sdt{\isacharunderscore}{\kern0pt}tab{\isacharunderscore}{\kern0pt}tiny%
\isanewline%
}%
\SNIP{SIGA-Paper-Statements:thm:sdt-tab-tiny-1}{%
\isa{\isaconst{sdt{\isacharunderscore}{\kern0pt}tab}\ \isaconst{sri{\isacharunderscore}{\kern0pt}nlt}\ \isaconst{sri{\isacharunderscore}{\kern0pt}nR}\ {\isacharbraceleft}{\kern0pt}{\isadigit{1}}{\isadigit{0}}{\isacharbraceright}{\kern0pt}\ {\isacharparenleft}{\kern0pt}{\isasymlambda}{\isacharunderscore}{\kern0pt}{\isachardot}{\kern0pt}\ {\isadigit{1}}{\isacharparenright}{\kern0pt}\ {\isacharparenleft}{\kern0pt}{\isasymlambda}{\isacharunderscore}{\kern0pt}{\isachardot}{\kern0pt}\ {\isadigit{0}}{\isacharparenright}{\kern0pt}\ \isaconst{sri{\isacharunderscore}{\kern0pt}tiny{\isacharunderscore}{\kern0pt}ante}}%
}%
\SNIP{SIGA-Paper-Statements:thm:sdt-tiny-decided-iga-0}{%
\isakeywordONE{thm}\isamarkupfalse%
\ sdt{\isacharunderscore}{\kern0pt}tiny{\isacharunderscore}{\kern0pt}decided{\isacharunderscore}{\kern0pt}iga%
\isanewline%
}%
\SNIP{SIGA-Paper-Statements:thm:sdt-tiny-decided-iga-1}{%
\isa{\isaconst{sri{\isacharunderscore}{\kern0pt}tab{\isachardot}{\kern0pt}sdt{\isacharunderscore}{\kern0pt}decided}\ {\isacharbraceleft}{\kern0pt}{\isadigit{1}}{\isadigit{0}}{\isacharbraceright}{\kern0pt}\ {\isacharparenleft}{\kern0pt}{\isasymlambda}{\isacharunderscore}{\kern0pt}{\isachardot}{\kern0pt}\ {\isadigit{1}}{\isacharparenright}{\kern0pt}\ \isaconst{sri{\isacharunderscore}{\kern0pt}tiny{\isacharunderscore}{\kern0pt}ante}\ {\isacharparenleft}{\kern0pt}\isaconst{prf{\isacharunderscore}{\kern0pt}derives{\isachardot}{\kern0pt}entails}\ \isaconst{gi{\isachardot}{\kern0pt}derives}{\isacharparenright}{\kern0pt}}%
}%
\SNIP{SIGA-Paper-Statements:thm:n2pr-sc-good-0}{%
\isakeywordONE{thm}\isamarkupfalse%
\ n{\isadigit{2}}pr{\isacharunderscore}{\kern0pt}sc{\isacharunderscore}{\kern0pt}good%
\isanewline%
}%
\SNIP{SIGA-Paper-Statements:thm:n2pr-sc-good-1}{%
\isa{{\isasymlbrakk}\isaconst{n{\isadigit{2}}pr}\ {\isacharparenleft}{\kern0pt}{\isasymlambda}\isabound{x}\ \isabound{y}{\isachardot}{\kern0pt}\ {\isasymlbrace}\isabound{x}\ {\isasymin}\ \isavar{A}{\isasymrbrace}{\isacharparenright}{\kern0pt}{\isacharsemicolon}{\kern0pt}\ \isaconst{n{\isadigit{2}}pr}\ \isavar{p}{\isasymrbrakk}\ {\isasymLongrightarrow}\ \isaconst{n{\isadigit{2}}pr}\ {\isacharparenleft}{\kern0pt}{\isasymlambda}\isabound{x}\ \isabound{y}{\isachardot}{\kern0pt}\ {\isasymlbrace}\isaconst{sc{\isacharunderscore}{\kern0pt}good}\ \isavar{A}\ {\isacharparenleft}{\kern0pt}\isavar{p}\ \isabound{x}\ \isabound{y}{\isacharparenright}{\kern0pt}{\isasymrbrace}{\isacharparenright}{\kern0pt}}%
}%
\SNIP{SIGA-Paper-Statements:context:gi+5-0}{%
\isakeywordONE{context}\isamarkupfalse%
\ gi%
}%
\SNIP{SIGA-Paper-Statements:thm:sdt-vacc-not-decided-0}{%
\isakeywordONE{thm}\isamarkupfalse%
\ sdt{\isacharunderscore}{\kern0pt}vacc{\isacharunderscore}{\kern0pt}not{\isacharunderscore}{\kern0pt}decided%
\isanewline%
}%
\SNIP{SIGA-Paper-Statements:thm:sdt-vacc-not-decided-1}{%
\isa{{\isasymnot}\ {\isacharparenleft}{\kern0pt}{\isasymforall}\isabound{{\isasymDelta}}\ \isabound{d}{\isachardot}{\kern0pt}\ \isaconst{wfc}\ \isabound{{\isasymDelta}}\ {\isasymlongrightarrow}\ \isabound{{\isasymDelta}}\ {\isasymturnstile}\ \isabound{d}\ \isactrlbold N\ {\isasymlongrightarrow}\ \isabound{{\isasymDelta}}\ {\isasymturnstile}\ \isaconst{rga{\isachardot}{\kern0pt}vAcc}\ \isactrlbold {\isasymcdot}\ \isabound{d}\ \isactrlbold B{\isacharparenright}{\kern0pt}}%
}%
\SNIP{SIGA-Paper-Statements:context:gi+6-0}{%
\isakeywordONE{context}\isamarkupfalse%
\ gi%
}%
\SNIP{SIGA-Paper-Statements:thm:gi-not-WF-of-emb-0}{%
\isakeywordONE{thm}\isamarkupfalse%
\ gi{\isacharunderscore}{\kern0pt}not{\isacharunderscore}{\kern0pt}WF{\isacharunderscore}{\kern0pt}of{\isacharunderscore}{\kern0pt}emb%
\isanewline%
}%
\SNIP{SIGA-Paper-Statements:thm:gi-not-WF-of-emb-1}{%
\isa{{\isasymlbrakk}\isaconst{Syntax{\isacharunderscore}{\kern0pt}Term{\isachardot}{\kern0pt}closed}\ \isavar{D}{\isacharsemicolon}{\kern0pt}\ \isaconst{Syntax{\isacharunderscore}{\kern0pt}Term{\isachardot}{\kern0pt}closed}\ \isavar{R}{\isacharsemicolon}{\kern0pt}\ {\isasymAnd}\isabound{m}{\isachardot}{\kern0pt}\ \isaconst{rga{\isachardot}{\kern0pt}omv}\ {\isacharparenleft}{\kern0pt}\isavar{D}\ \isactrlbold {\isasymcdot}\ {\isacharparenleft}{\kern0pt}\isactrlbold n\isabound{m}{\isacharparenright}{\kern0pt}{\isacharparenright}{\kern0pt}\ {\isasymlbrace}\isaconst{True}{\isasymrbrace}{\isacharsemicolon}{\kern0pt}\ {\isasymAnd}\isabound{s}\ \isabound{x}{\isachardot}{\kern0pt}\ {\isasymlbrakk}\isaconst{veb{\isacharunderscore}{\kern0pt}valid}\ \isabound{s}{\isacharsemicolon}{\kern0pt}\ \isaconst{veb{\isacharunderscore}{\kern0pt}valid}\ \isabound{x}{\isacharsemicolon}{\kern0pt}\ \isaconst{veb{\isacharunderscore}{\kern0pt}lt}\ \isabound{s}\ \isabound{x}{\isacharsemicolon}{\kern0pt}\ \isaconst{veb{\isacharunderscore}{\kern0pt}lt}\ \isabound{x}\ \isaconst{rga{\isachardot}{\kern0pt}veb{\isacharunderscore}{\kern0pt}pw}{\isasymrbrakk}\ {\isasymLongrightarrow}\ {\isacharparenleft}{\kern0pt}\isavar{g}\ \isabound{s}{\isacharcomma}{\kern0pt}\ \isavar{g}\ \isabound{x}{\isacharparenright}{\kern0pt}\ {\isasymin}\ \isaconst{rga{\isachardot}{\kern0pt}accRelN}\ \isavar{R}{\isasymrbrakk}\ {\isasymLongrightarrow}\ {\isasymnot}\ {\isasymemptyset}\ {\isasymturnstile}\ \isaconst{rga{\isachardot}{\kern0pt}trmWF}\ \isavar{D}\ \isavar{R}}%
}%
\SNIP{SIGA-Paper-Statements:thm:gi-WF-omega-0}{%
\isakeywordONE{thm}\isamarkupfalse%
\ gi{\isacharunderscore}{\kern0pt}WF{\isacharunderscore}{\kern0pt}omega%
\isanewline%
}%
\SNIP{SIGA-Paper-Statements:thm:gi-WF-omega-1}{%
\isa{{\isasymemptyset}\ {\isasymturnstile}\ \isaconst{rga{\isachardot}{\kern0pt}trmWF}\ \isaconst{rga{\isachardot}{\kern0pt}trmNatD}\ \isaconst{rga{\isachardot}{\kern0pt}ltOp}}%
}%
\SNIP{SIGA-Paper-Statements:thm:gi-acc-iff-below-pw-0}{%
\isakeywordONE{thm}\isamarkupfalse%
\ gi{\isacharunderscore}{\kern0pt}acc{\isacharunderscore}{\kern0pt}iff{\isacharunderscore}{\kern0pt}below{\isacharunderscore}{\kern0pt}pw%
\isanewline%
}%
\SNIP{SIGA-Paper-Statements:thm:gi-acc-iff-below-pw-1}{%
\isa{\isaconst{veb{\isacharunderscore}{\kern0pt}valid}\ \isavar{x}\ {\isasymLongrightarrow}\ {\isacharparenleft}{\kern0pt}{\isasymemptyset}\ {\isasymturnstile}\ \isaconst{rga{\isachardot}{\kern0pt}vAcc}\ \isactrlbold {\isasymcdot}\ {\isacharparenleft}{\kern0pt}\isactrlbold n\isaconst{veb{\isacharunderscore}{\kern0pt}code}\ \isavar{x}{\isacharparenright}{\kern0pt}{\isacharparenright}{\kern0pt}\ {\isacharequal}{\kern0pt}\ \isaconst{veb{\isacharunderscore}{\kern0pt}lt}\ \isavar{x}\ \isaconst{rga{\isachardot}{\kern0pt}veb{\isacharunderscore}{\kern0pt}pw}}%
}%
\SNIP{SIGA-Paper-Statements:context:rga+35-0}{%
\isakeywordONE{context}\isamarkupfalse%
\ rga%
}%
\SNIP{SIGA-Paper-Statements:thm:pa-ChkPAr-complete-0}{%
\isakeywordONE{thm}\isamarkupfalse%
\ pa{\isacharunderscore}{\kern0pt}ChkPAr{\isacharunderscore}{\kern0pt}complete%
\isanewline%
}%
\SNIP{SIGA-Paper-Statements:thm:pa-ChkPAr-complete-1}{%
\isa{\isaconst{pa{\isacharunderscore}{\kern0pt}derives}\ {\isacharbraceleft}{\kern0pt}{\isacharbar}{\kern0pt}{\isacharbar}{\kern0pt}{\isacharbraceright}{\kern0pt}\ {\isacharbraceleft}{\kern0pt}{\isacharbar}{\kern0pt}{\isacharbar}{\kern0pt}{\isacharbraceright}{\kern0pt}\ \isavar{{\isasymphi}}\ {\isasymLongrightarrow}\ {\isasymexists}\isabound{L}{\isachardot}{\kern0pt}\ {\isasymemptyset}\ {\isasymturnstile}\ \isaconst{pChkD}\ \isaconst{paArIdx}\ {\isacharparenleft}{\kern0pt}\isactrlbold n\isabound{L}{\isacharparenright}{\kern0pt}\ {\isacharparenleft}{\kern0pt}\isactrlbold n{\isasymlbrace}\isavar{{\isasymphi}}{\isasymrbrace}{\isacharparenright}{\kern0pt}}%
}%
\SNIP{SIGA-Paper-Statements:thm:otw-row-otk-0}{%
\isakeywordONE{thm}\isamarkupfalse%
\ otw{\isacharunderscore}{\kern0pt}row{\isacharunderscore}{\kern0pt}otk%
\isanewline%
}%
\SNIP{SIGA-Paper-Statements:thm:otw-row-otk-1}{%
\isa{\isaconst{accRelO}\ {\isacharparenleft}{\kern0pt}\isaconst{oOpCK}\ \isavar{k}{\isacharparenright}{\kern0pt}\ {\isacharequal}{\kern0pt}\ \isaconst{inv{\isacharunderscore}{\kern0pt}image}\ {\isacharparenleft}{\kern0pt}\isaconst{otw{\isacharunderscore}{\kern0pt}segrel}\ {\isacharparenleft}{\kern0pt}\isaconst{otw{\isacharunderscore}{\kern0pt}Bk}\ \isavar{k}{\isacharparenright}{\kern0pt}{\isacharparenright}{\kern0pt}\ {\isacharparenleft}{\kern0pt}\isaconst{otw{\isacharunderscore}{\kern0pt}emb}\ {\isasymcirc}\ \isaconst{ot{\isacharunderscore}{\kern0pt}dec}{\isacharparenright}{\kern0pt}\isasep\isanewline
}%
\SNIP{SIGA-Paper-Statements:thm:otw-row-otk-2}{%
\isaconst{otw{\isacharunderscore}{\kern0pt}seg}\ {\isacharparenleft}{\kern0pt}\isaconst{otw{\isacharunderscore}{\kern0pt}Bk}\ \isavar{k}{\isacharparenright}{\kern0pt}\ {\isasymsubseteq}\ {\isacharparenleft}{\kern0pt}\isaconst{otw{\isacharunderscore}{\kern0pt}emb}\ {\isasymcirc}\ \isaconst{ot{\isacharunderscore}{\kern0pt}dec}{\isacharparenright}{\kern0pt}\ {\isacharbackquote}{\kern0pt}\ \isactrlbold {\isasymnat}}%
}%
\SNIP{SIGA-Paper-Statements:thm:otw-row-omega-0}{%
\isakeywordONE{thm}\isamarkupfalse%
\ otw{\isacharunderscore}{\kern0pt}row{\isacharunderscore}{\kern0pt}omega%
\isanewline%
}%
\SNIP{SIGA-Paper-Statements:thm:otw-row-omega-1}{%
\isa{\isaconst{accRelO}\ \isaconst{oOpC}\ {\isacharequal}{\kern0pt}\ \isaconst{inv{\isacharunderscore}{\kern0pt}image}\ {\isacharparenleft}{\kern0pt}\isaconst{otw{\isacharunderscore}{\kern0pt}segrel}\ \isaconst{otw{\isacharunderscore}{\kern0pt}Bw}{\isacharparenright}{\kern0pt}\ {\isacharparenleft}{\kern0pt}\isaconst{otw{\isacharunderscore}{\kern0pt}emb}\ {\isasymcirc}\ \isaconst{ot{\isacharunderscore}{\kern0pt}dec}{\isacharparenright}{\kern0pt}\isasep\isanewline
}%
\SNIP{SIGA-Paper-Statements:thm:otw-row-omega-2}{%
\isaconst{otw{\isacharunderscore}{\kern0pt}seg}\ \isaconst{otw{\isacharunderscore}{\kern0pt}Bw}\ {\isasymsubseteq}\ {\isacharparenleft}{\kern0pt}\isaconst{otw{\isacharunderscore}{\kern0pt}emb}\ {\isasymcirc}\ \isaconst{ot{\isacharunderscore}{\kern0pt}dec}{\isacharparenright}{\kern0pt}\ {\isacharbackquote}{\kern0pt}\ \isactrlbold {\isasymnat}}%
}%
\SNIP{SIGA-Paper-Statements:thm:ot-rd-iso-0}{%
\isakeywordONE{thm}\isamarkupfalse%
\ ot{\isacharunderscore}{\kern0pt}rd{\isacharunderscore}{\kern0pt}iso%
\isanewline%
}%
\SNIP{SIGA-Paper-Statements:thm:ot-rd-iso-1}{%
\isa{\isaconst{bh{\isacharunderscore}{\kern0pt}lt}\ \isavar{x}\ \isavar{y}\ {\isacharequal}{\kern0pt}\ \isaconst{ot{\isacharunderscore}{\kern0pt}lt}\ {\isacharparenleft}{\kern0pt}\isaconst{ot{\isacharunderscore}{\kern0pt}rd}\ \isavar{x}{\isacharparenright}{\kern0pt}\ {\isacharparenleft}{\kern0pt}\isaconst{ot{\isacharunderscore}{\kern0pt}rd}\ \isavar{y}{\isacharparenright}{\kern0pt}\isasep\isanewline
}%
\SNIP{SIGA-Paper-Statements:thm:ot-rd-iso-2}{%
\isaconst{bh{\isacharunderscore}{\kern0pt}valid}\ \isavar{x}\ {\isacharequal}{\kern0pt}\ \isaconst{ot{\isacharunderscore}{\kern0pt}valid}\ {\isacharparenleft}{\kern0pt}\isaconst{ot{\isacharunderscore}{\kern0pt}rd}\ \isavar{x}{\isacharparenright}{\kern0pt}\isasep\isanewline
}%
\SNIP{SIGA-Paper-Statements:thm:ot-rd-iso-3}{%
{\isasymlbrakk}\isaconst{ot{\isacharunderscore}{\kern0pt}valid}\ \isavar{z}{\isacharsemicolon}{\kern0pt}\ \isaconst{ot{\isacharunderscore}{\kern0pt}lvb}\ {\isadigit{1}}\ \isavar{z}{\isasymrbrakk}\ {\isasymLongrightarrow}\ {\isasymexists}\isabound{y}{\isachardot}{\kern0pt}\ \isaconst{bh{\isacharunderscore}{\kern0pt}valid}\ \isabound{y}\ {\isasymand}\ \isaconst{ot{\isacharunderscore}{\kern0pt}rd}\ \isabound{y}\ {\isacharequal}{\kern0pt}\ \isavar{z}}%
}%
\SNIP{SIGA-Paper-Statements:thm:otw-seg-cnk-0}{%
\isakeywordONE{thm}\isamarkupfalse%
\ otw{\isacharunderscore}{\kern0pt}seg{\isacharunderscore}{\kern0pt}cnk%
\isanewline%
}%
\SNIP{SIGA-Paper-Statements:thm:otw-seg-cnk-1}{%
\isa{\isaconst{otw{\isacharunderscore}{\kern0pt}valid}\ \isavar{y}\ {\isasymLongrightarrow}\ \isaconst{otw{\isacharunderscore}{\kern0pt}lt}\ \isavar{y}\ {\isacharparenleft}{\kern0pt}\isaconst{otw{\isacharunderscore}{\kern0pt}Bk}\ \isavar{k}{\isacharparenright}{\kern0pt}\ {\isacharequal}{\kern0pt}\ {\isacharparenleft}{\kern0pt}{\isasymexists}\isabound{n}{\isachardot}{\kern0pt}\ \isaconst{otw{\isacharunderscore}{\kern0pt}lt}\ \isavar{y}\ {\isacharparenleft}{\kern0pt}\isaconst{otw{\isacharunderscore}{\kern0pt}emb}\ {\isacharparenleft}{\kern0pt}\isaconst{otw{\isacharunderscore}{\kern0pt}cnk}\ \isavar{k}\ \isabound{n}{\isacharparenright}{\kern0pt}{\isacharparenright}{\kern0pt}{\isacharparenright}{\kern0pt}}%
}%
\SNIP{SIGA-Paper-Statements:context:itb-0}{%
\isakeywordONE{context}\isamarkupfalse%
\ itb%
}%
\SNIP{SIGA-Paper-Statements:thm:up-itb-not-omega-sound-0}{%
\isakeywordONE{thm}\isamarkupfalse%
\ up{\isacharunderscore}{\kern0pt}itb{\isacharunderscore}{\kern0pt}not{\isacharunderscore}{\kern0pt}omega{\isacharunderscore}{\kern0pt}sound%
\isanewline%
}%
\SNIP{SIGA-Paper-Statements:thm:up-itb-not-omega-sound-1}{%
\isa{{\isasymnot}\ {\isacharparenleft}{\kern0pt}{\isasymforall}\isabound{c}{\isachardot}{\kern0pt}\ \isaconst{prf{\isacharunderscore}{\kern0pt}derives{\isachardot}{\kern0pt}entails}\ \isaconst{itb{\isacharunderscore}{\kern0pt}derives}\ {\isasymemptyset}\ \isabound{c}\ {\isasymlongrightarrow}\ \isaconst{rga{\isachardot}{\kern0pt}omv}\ \isabound{c}\ {\isasymlbrace}\isaconst{True}{\isasymrbrace}{\isacharparenright}{\kern0pt}}%
}%
\SNIP{SIGA-Paper-Statements:context:sgf-host+3-0}{%
\isakeywordONE{context}\isamarkupfalse%
\ sgf{\isacharunderscore}{\kern0pt}host%
}%
\SNIP{SIGA-Paper-Statements:thm:sgc-ConRGA-of-gentzen-0}{%
\isakeywordONE{thm}\isamarkupfalse%
\ sgc{\isacharunderscore}{\kern0pt}ConRGA{\isacharunderscore}{\kern0pt}of{\isacharunderscore}{\kern0pt}gentzen%
\isanewline%
}%
\SNIP{SIGA-Paper-Statements:thm:sgc-ConRGA-of-gentzen-1}{%
\isa{{\isasymlbrakk}\isaconst{GRed}\ \isavar{r}\ \isavar{od}\ \isavar{lt}{\isacharsemicolon}{\kern0pt}\ \isaconst{gzIter}\ \isavar{F}\ \isavar{r}{\isacharsemicolon}{\kern0pt}\ \isaconst{entails}\ {\isasymemptyset}\ {\isacharparenleft}{\kern0pt}\isactrlbold A\ \isactrlbold {\isasymcdot}\ {\isacharparenleft}{\kern0pt}\isactrlbold {\isasymlambda}{\isacharparenleft}{\kern0pt}\isavar{od}\ \isactrlbold {\isasymcdot}\ \isactrlbold v\isactrlsub {\isadigit{0}}\ \isactrlbold N{\isacharparenright}{\kern0pt}{\isacharparenright}{\kern0pt}{\isacharparenright}{\kern0pt}{\isacharsemicolon}{\kern0pt}\ \isaconst{entails}\ {\isasymemptyset}\ {\isacharparenleft}{\kern0pt}\isaconst{gzCmpR}\ \isavar{R}\ \isavar{lt}{\isacharparenright}{\kern0pt}{\isacharsemicolon}{\kern0pt}\ \isaconst{Syntax{\isacharunderscore}{\kern0pt}Term{\isachardot}{\kern0pt}closed}\ \isavar{R}{\isacharsemicolon}{\kern0pt}\ \isaconst{wft}\ \isavar{R}{\isacharsemicolon}{\kern0pt}\ {\isasymemptyset}\ {\isasymturnstile}\ \isaconst{trmWF}\ \isaconst{trmNatD}\ \isavar{R}{\isasymrbrakk}\ {\isasymLongrightarrow}\ {\isasymemptyset}\ {\isasymturnstile}\ \isaconst{ConRGA}}%
}%
\SNIP{SIGA-Paper-Statements:thm:sgc-B87-T-0}{%
\isakeywordONE{thm}\isamarkupfalse%
\ sgc{\isacharunderscore}{\kern0pt}B{\isadigit{8}}{\isadigit{7}}{\isacharunderscore}{\kern0pt}T%
\isanewline%
}%
\SNIP{SIGA-Paper-Statements:thm:sgc-B87-T-1}{%
\isa{{\isasymemptyset}\ {\isasymturnstile}\ \isaconst{trmWF}\ \isaconst{trmNatD}\ {\isacharparenleft}{\kern0pt}\isaconst{oOpCK}\ \isavar{k}{\isacharparenright}{\kern0pt}\ {\isasymLongrightarrow}\ {\isasymemptyset}\ {\isasymturnstile}\ \isaconst{sgcT}\ \isavar{k}}%
}%
\SNIP{SIGA-Paper-Statements:context:rga+36-0}{%
\isakeywordONE{context}\isamarkupfalse%
\ rga%
}%
\SNIP{SIGA-Paper-Statements:thm:scs-IB-0}{%
\isakeywordONE{thm}\isamarkupfalse%
\ scs{\isacharunderscore}{\kern0pt}IB{\isachardot}{\kern0pt}intros%
\isanewline%
}%
\SNIP{SIGA-Paper-Statements:thm:scs-IB-1}{%
\isa{{\isasymlbrakk}\isavar{k}\ {\isasymin}\ \isavar{E}{\isacharsemicolon}{\kern0pt}\ \isaconst{length}\ \isavar{ts}\ {\isacharequal}{\kern0pt}\ \isavar{ar}\ \isavar{k}{\isacharsemicolon}{\kern0pt}\ \isaconst{wftx}\ \isavar{E}\ {\isacharparenleft}{\kern0pt}\isaconst{sri{\isacharunderscore}{\kern0pt}tab{\isachardot}{\kern0pt}sri{\isacharunderscore}{\kern0pt}F}\ \isavar{k}\ \isavar{ts}\ \isavar{b}{\isacharparenright}{\kern0pt}{\isacharsemicolon}{\kern0pt}\ {\isasymforall}\isabound{{\isasymphi}}{\isasymin}\isaconst{set}\ {\isacharparenleft}{\kern0pt}\isavar{bnd}\ \isavar{k}\ \isavar{ts}{\isacharparenright}{\kern0pt}{\isachardot}{\kern0pt}\ \isavar{P}\ {\isasymC}{\isasymlbrakk}\isavar{{\isasymGamma}}\ {\isasymturnstile}\ \isabound{{\isasymphi}}{\isasymrbrakk}{\isacharsemicolon}{\kern0pt}\ \isavar{P}\ {\isasymC}{\isasymlbrakk}\isavar{ante}\ \isavar{k}\ \isavar{ts}\ {\isasymtriangleright}\ \isavar{{\isasymGamma}}\ {\isasymturnstile}\ \isavar{b}{\isasymrbrakk}{\isasymrbrakk}\ {\isasymLongrightarrow}\ \isaconst{scs{\isacharunderscore}{\kern0pt}IB}\ \isavar{E}\ \isavar{ar}\ \isavar{ante}\ \isavar{bnd}\ \isavar{P}\ \isavar{{\isasymGamma}}\ {\isacharparenleft}{\kern0pt}\isaconst{sri{\isacharunderscore}{\kern0pt}tab{\isachardot}{\kern0pt}sri{\isacharunderscore}{\kern0pt}F}\ \isavar{k}\ \isavar{ts}\ \isavar{b}{\isacharparenright}{\kern0pt}}%
}%
\SNIP{SIGA-Paper-Statements:thm:scs-derives-def-0}{%
\isakeywordONE{thm}\isamarkupfalse%
\ scs{\isacharunderscore}{\kern0pt}derives{\isacharunderscore}{\kern0pt}def%
\isanewline%
}%
\SNIP{SIGA-Paper-Statements:thm:scs-derives-def-1}{%
\isa{\isaconst{scs{\isacharunderscore}{\kern0pt}derives}\ \isavar{E}\ \isavar{ar}\ \isavar{ante}\ \isavar{X}\ \isavar{bnd}\ \isavar{P}\ \isavar{{\isasymGamma}}\ \isavar{c}\ {\isacharequal}{\kern0pt}\ {\isacharparenleft}{\kern0pt}\isavar{P}\ {\isasymD}{\isasymlbrakk}\isavar{{\isasymGamma}}\ {\isasymturnstile}\ \isavar{c}{\isasymrbrakk}\ {\isasymor}\ \isaconst{sct{\isacharunderscore}{\kern0pt}wrows}\ \isavar{E}\ \isavar{P}\ \isavar{{\isasymGamma}}\ \isavar{c}\ {\isasymor}\ \isaconst{sct{\isacharunderscore}{\kern0pt}nind}\ \isavar{E}\ \isavar{P}\ \isavar{{\isasymGamma}}\ \isavar{c}\ {\isasymor}\ \isaconst{scs{\isacharunderscore}{\kern0pt}IB}\ \isavar{E}\ \isavar{ar}\ \isavar{ante}\ \isavar{bnd}\ \isavar{P}\ \isavar{{\isasymGamma}}\ \isavar{c}\ {\isasymor}\ \isaconst{sct{\isacharunderscore}{\kern0pt}E}\ \isavar{E}\ \isavar{ar}\ \isavar{ante}\ \isavar{P}\ \isavar{{\isasymGamma}}\ \isavar{c}\ {\isasymor}\ \isavar{X}\ \isavar{P}\ \isavar{{\isasymGamma}}\ \isavar{c}{\isacharparenright}{\kern0pt}}%
}%
\SNIP{SIGA-Paper-Statements:thm:scs-ante-def-0}{%
\isakeywordONE{thm}\isamarkupfalse%
\ scs{\isacharunderscore}{\kern0pt}ante{\isacharunderscore}{\kern0pt}def%
\isanewline%
}%
\SNIP{SIGA-Paper-Statements:thm:scs-ante-def-1}{%
\isa{\isaconst{scs{\isacharunderscore}{\kern0pt}ante}\ \isavar{k}\ \isavar{ts}\ {\isasymequiv}\ \isaconst{hd}\ \isavar{ts}}%
}%
\SNIP{SIGA-Paper-Statements:thm:scs-host-0}{%
\isakeywordONE{thm}\isamarkupfalse%
\ scs{\isacharunderscore}{\kern0pt}host%
\isanewline%
}%
\SNIP{SIGA-Paper-Statements:thm:scs-host-1}{%
\isa{\isaconst{sri{\isacharunderscore}{\kern0pt}host}\ \isaconst{sri{\isacharunderscore}{\kern0pt}nlt}\ \isaconst{sri{\isacharunderscore}{\kern0pt}nR}\ {\isacharbraceleft}{\kern0pt}{\isadigit{1}}{\isadigit{0}}{\isacharbraceright}{\kern0pt}\ {\isacharparenleft}{\kern0pt}{\isasymlambda}{\isacharunderscore}{\kern0pt}{\isachardot}{\kern0pt}\ {\isadigit{1}}{\isacharparenright}{\kern0pt}\ {\isacharparenleft}{\kern0pt}{\isasymlambda}{\isacharunderscore}{\kern0pt}{\isachardot}{\kern0pt}\ {\isadigit{0}}{\isacharparenright}{\kern0pt}\ \isaconst{scs{\isacharunderscore}{\kern0pt}ante}\ \isaconst{sri{\isacharunderscore}{\kern0pt}noX}}%
}%
\SNIP{SIGA-Paper-Statements:thm:scs-tab-0}{%
\isakeywordONE{thm}\isamarkupfalse%
\ scs{\isacharunderscore}{\kern0pt}tab%
\isanewline%
}%
\SNIP{SIGA-Paper-Statements:thm:scs-tab-1}{%
\isa{\isaconst{sri{\isacharunderscore}{\kern0pt}tab}\ \isaconst{sri{\isacharunderscore}{\kern0pt}nlt}\ \isaconst{sri{\isacharunderscore}{\kern0pt}nR}\ {\isacharbraceleft}{\kern0pt}{\isadigit{1}}{\isadigit{0}}{\isacharbraceright}{\kern0pt}\ {\isacharparenleft}{\kern0pt}{\isasymlambda}{\isacharunderscore}{\kern0pt}{\isachardot}{\kern0pt}\ {\isadigit{1}}{\isacharparenright}{\kern0pt}\ {\isacharparenleft}{\kern0pt}{\isasymlambda}{\isacharunderscore}{\kern0pt}{\isachardot}{\kern0pt}\ {\isadigit{0}}{\isacharparenright}{\kern0pt}\ \isaconst{scs{\isacharunderscore}{\kern0pt}ante}}%
}%
\SNIP{SIGA-Paper-Statements:thm:scs-curry-0}{%
\isakeywordONE{thm}\isamarkupfalse%
\ scs{\isacharunderscore}{\kern0pt}curry%
\isanewline%
}%
\SNIP{SIGA-Paper-Statements:thm:scs-curry-1}{%
\isa{\isaconst{prf{\isacharunderscore}{\kern0pt}derives{\isachardot}{\kern0pt}entails}\ {\isacharparenleft}{\kern0pt}\isaconst{scs{\isacharunderscore}{\kern0pt}derives}\ {\isacharbraceleft}{\kern0pt}{\isadigit{1}}{\isadigit{0}}{\isacharbraceright}{\kern0pt}\ {\isacharparenleft}{\kern0pt}{\isasymlambda}{\isacharunderscore}{\kern0pt}{\isachardot}{\kern0pt}\ {\isadigit{1}}{\isacharparenright}{\kern0pt}\ \isaconst{scs{\isacharunderscore}{\kern0pt}ante}\ \isaconst{sri{\isacharunderscore}{\kern0pt}noX}\ {\isacharparenleft}{\kern0pt}{\isasymlambda}{\isacharunderscore}{\kern0pt}\ {\isacharunderscore}{\kern0pt}{\isachardot}{\kern0pt}\ {\isacharbrackleft}{\kern0pt}{\isacharbrackright}{\kern0pt}{\isacharparenright}{\kern0pt}{\isacharparenright}{\kern0pt}\ {\isasymemptyset}\ {\isacharparenleft}{\kern0pt}\isactrlbold {\isadigit{0}}\ \isactrlbold {\isacharequal}{\kern0pt}\ \isactrlbold n{\isadigit{1}}{\isacharparenright}{\kern0pt}}%
}%
\SNIP{SIGA-Paper-Statements:thm:scs-sound-0}{%
\isakeywordONE{thm}\isamarkupfalse%
\ scs{\isacharunderscore}{\kern0pt}sound%
\isanewline%
}%
\SNIP{SIGA-Paper-Statements:thm:scs-sound-1}{%
\isa{\isaconst{sri{\isacharunderscore}{\kern0pt}sound}\ \isaconst{sri{\isacharunderscore}{\kern0pt}nlt}\ \isaconst{sri{\isacharunderscore}{\kern0pt}nR}\ {\isacharbraceleft}{\kern0pt}{\isadigit{1}}{\isadigit{0}}{\isacharbraceright}{\kern0pt}\ {\isacharparenleft}{\kern0pt}{\isasymlambda}{\isacharunderscore}{\kern0pt}{\isachardot}{\kern0pt}\ {\isadigit{1}}{\isacharparenright}{\kern0pt}\ {\isacharparenleft}{\kern0pt}{\isasymlambda}{\isacharunderscore}{\kern0pt}{\isachardot}{\kern0pt}\ {\isadigit{0}}{\isacharparenright}{\kern0pt}\ \isaconst{scs{\isacharunderscore}{\kern0pt}ante}\ \isaconst{sri{\isacharunderscore}{\kern0pt}noX}}%
}%
\SNIP{SIGA-Paper-Statements:thm:scs-consistent-0}{%
\isakeywordONE{thm}\isamarkupfalse%
\ scs{\isacharunderscore}{\kern0pt}consistent%
\isanewline%
}%
\SNIP{SIGA-Paper-Statements:thm:scs-consistent-1}{%
\isa{{\isasymnot}\ \isaconst{prf{\isacharunderscore}{\kern0pt}derives{\isachardot}{\kern0pt}entails}\ {\isacharparenleft}{\kern0pt}\isaconst{sri{\isacharunderscore}{\kern0pt}host{\isachardot}{\kern0pt}sri{\isacharunderscore}{\kern0pt}derives}\ {\isacharbraceleft}{\kern0pt}{\isadigit{1}}{\isadigit{0}}{\isacharbraceright}{\kern0pt}\ {\isacharparenleft}{\kern0pt}{\isasymlambda}{\isacharunderscore}{\kern0pt}{\isachardot}{\kern0pt}\ {\isadigit{1}}{\isacharparenright}{\kern0pt}\ \isaconst{scs{\isacharunderscore}{\kern0pt}ante}\ \isaconst{sri{\isacharunderscore}{\kern0pt}noX}\ {\isacharparenleft}{\kern0pt}{\isasymlambda}{\isacharunderscore}{\kern0pt}\ {\isacharunderscore}{\kern0pt}{\isachardot}{\kern0pt}\ {\isacharbrackleft}{\kern0pt}{\isacharbrackright}{\kern0pt}{\isacharparenright}{\kern0pt}{\isacharparenright}{\kern0pt}\ {\isasymemptyset}\ {\isacharparenleft}{\kern0pt}\isactrlbold {\isadigit{0}}\ \isactrlbold {\isacharequal}{\kern0pt}\ \isactrlbold n{\isadigit{1}}{\isacharparenright}{\kern0pt}}%
}%
\SNIP{SIGA-Paper-Statements:thm:scs-strict-consistent-0}{%
\isakeywordONE{thm}\isamarkupfalse%
\ scs{\isacharunderscore}{\kern0pt}strict{\isacharunderscore}{\kern0pt}consistent%
\isanewline%
}%
\SNIP{SIGA-Paper-Statements:thm:scs-strict-consistent-1}{%
\isa{{\isasymnot}\ \isaconst{prf{\isacharunderscore}{\kern0pt}derives{\isachardot}{\kern0pt}entails}\ {\isacharparenleft}{\kern0pt}\isaconst{sct{\isacharunderscore}{\kern0pt}derives}\ {\isacharbraceleft}{\kern0pt}{\isadigit{1}}{\isadigit{0}}{\isacharbraceright}{\kern0pt}\ {\isacharparenleft}{\kern0pt}{\isasymlambda}{\isacharunderscore}{\kern0pt}{\isachardot}{\kern0pt}\ {\isadigit{1}}{\isacharparenright}{\kern0pt}\ \isaconst{scs{\isacharunderscore}{\kern0pt}ante}\ \isaconst{sri{\isacharunderscore}{\kern0pt}noX}\ {\isacharparenleft}{\kern0pt}{\isasymlambda}{\isacharunderscore}{\kern0pt}\ {\isacharunderscore}{\kern0pt}{\isachardot}{\kern0pt}\ {\isacharbrackleft}{\kern0pt}{\isacharbrackright}{\kern0pt}{\isacharparenright}{\kern0pt}{\isacharparenright}{\kern0pt}\ {\isasymemptyset}\ {\isacharparenleft}{\kern0pt}\isactrlbold {\isadigit{0}}\ \isactrlbold {\isacharequal}{\kern0pt}\ \isactrlbold n{\isadigit{1}}{\isacharparenright}{\kern0pt}}%
}%
\SNIP{SIGA-Paper-Statements:thm:scs-Y-not-N-0}{%
\isakeywordONE{thm}\isamarkupfalse%
\ scs{\isacharunderscore}{\kern0pt}Y{\isacharunderscore}{\kern0pt}not{\isacharunderscore}{\kern0pt}N%
\isanewline%
}%
\SNIP{SIGA-Paper-Statements:thm:scs-Y-not-N-1}{%
\isa{{\isasymnot}\ \isaconst{prf{\isacharunderscore}{\kern0pt}derives{\isachardot}{\kern0pt}entails}\ {\isacharparenleft}{\kern0pt}\isaconst{sri{\isacharunderscore}{\kern0pt}host{\isachardot}{\kern0pt}sri{\isacharunderscore}{\kern0pt}derives}\ {\isacharbraceleft}{\kern0pt}{\isadigit{1}}{\isadigit{0}}{\isacharbraceright}{\kern0pt}\ {\isacharparenleft}{\kern0pt}{\isasymlambda}{\isacharunderscore}{\kern0pt}{\isachardot}{\kern0pt}\ {\isadigit{1}}{\isacharparenright}{\kern0pt}\ \isaconst{scs{\isacharunderscore}{\kern0pt}ante}\ \isaconst{sri{\isacharunderscore}{\kern0pt}noX}\ {\isacharparenleft}{\kern0pt}{\isasymlambda}{\isacharunderscore}{\kern0pt}\ {\isacharunderscore}{\kern0pt}{\isachardot}{\kern0pt}\ {\isacharbrackleft}{\kern0pt}{\isacharbrackright}{\kern0pt}{\isacharparenright}{\kern0pt}{\isacharparenright}{\kern0pt}\ {\isasymemptyset}\ {\isacharparenleft}{\kern0pt}\isaconst{sri{\isacharunderscore}{\kern0pt}host{\isachardot}{\kern0pt}sri{\isacharunderscore}{\kern0pt}cfix}\ {\isadigit{1}}{\isadigit{0}}\ \isactrlbold N{\isacharparenright}{\kern0pt}}%
}%
\SNIP{SIGA-Paper-Statements:thm:scs-C-not-derivable-0}{%
\isakeywordONE{thm}\isamarkupfalse%
\ scs{\isacharunderscore}{\kern0pt}C{\isacharunderscore}{\kern0pt}not{\isacharunderscore}{\kern0pt}derivable%
\isanewline%
}%
\SNIP{SIGA-Paper-Statements:thm:scs-C-not-derivable-1}{%
\isa{{\isasymnot}\ \isaconst{prf{\isacharunderscore}{\kern0pt}derives{\isachardot}{\kern0pt}entails}\ {\isacharparenleft}{\kern0pt}\isaconst{sri{\isacharunderscore}{\kern0pt}host{\isachardot}{\kern0pt}sri{\isacharunderscore}{\kern0pt}derives}\ {\isacharbraceleft}{\kern0pt}{\isadigit{1}}{\isadigit{0}}{\isacharbraceright}{\kern0pt}\ {\isacharparenleft}{\kern0pt}{\isasymlambda}{\isacharunderscore}{\kern0pt}{\isachardot}{\kern0pt}\ {\isadigit{1}}{\isacharparenright}{\kern0pt}\ \isaconst{scs{\isacharunderscore}{\kern0pt}ante}\ \isaconst{sri{\isacharunderscore}{\kern0pt}noX}\ {\isacharparenleft}{\kern0pt}{\isasymlambda}{\isacharunderscore}{\kern0pt}\ {\isacharunderscore}{\kern0pt}{\isachardot}{\kern0pt}\ {\isacharbrackleft}{\kern0pt}{\isacharbrackright}{\kern0pt}{\isacharparenright}{\kern0pt}{\isacharparenright}{\kern0pt}\ {\isasymemptyset}\ {\isacharparenleft}{\kern0pt}\isaconst{sri{\isacharunderscore}{\kern0pt}tab{\isachardot}{\kern0pt}sri{\isacharunderscore}{\kern0pt}F}\ {\isadigit{1}}{\isadigit{0}}\ {\isacharbrackleft}{\kern0pt}\isaconst{sri{\isacharunderscore}{\kern0pt}host{\isachardot}{\kern0pt}sri{\isacharunderscore}{\kern0pt}cfix}\ {\isadigit{1}}{\isadigit{0}}{\isacharbrackright}{\kern0pt}\ {\isacharparenleft}{\kern0pt}\isactrlbold {\isadigit{0}}\ \isactrlbold {\isacharequal}{\kern0pt}\ \isactrlbold n{\isadigit{1}}{\isacharparenright}{\kern0pt}{\isacharparenright}{\kern0pt}}%
}%
\SNIP{SIGA-Paper-Statements:thm:scs-conditional-0}{%
\isakeywordONE{thm}\isamarkupfalse%
\ scs{\isacharunderscore}{\kern0pt}conditional%
\isanewline%
}%
\SNIP{SIGA-Paper-Statements:thm:scs-conditional-1}{%
\isa{\isaconst{prf{\isacharunderscore}{\kern0pt}derives{\isachardot}{\kern0pt}entails}\ {\isacharparenleft}{\kern0pt}\isaconst{sri{\isacharunderscore}{\kern0pt}host{\isachardot}{\kern0pt}sri{\isacharunderscore}{\kern0pt}derives}\ {\isacharbraceleft}{\kern0pt}{\isadigit{1}}{\isadigit{0}}{\isacharbraceright}{\kern0pt}\ {\isacharparenleft}{\kern0pt}{\isasymlambda}{\isacharunderscore}{\kern0pt}{\isachardot}{\kern0pt}\ {\isadigit{1}}{\isacharparenright}{\kern0pt}\ \isaconst{scs{\isacharunderscore}{\kern0pt}ante}\ \isaconst{sri{\isacharunderscore}{\kern0pt}noX}\ {\isacharparenleft}{\kern0pt}{\isasymlambda}{\isacharunderscore}{\kern0pt}\ {\isacharunderscore}{\kern0pt}{\isachardot}{\kern0pt}\ {\isacharbrackleft}{\kern0pt}{\isacharbrackright}{\kern0pt}{\isacharparenright}{\kern0pt}{\isacharparenright}{\kern0pt}\ {\isacharbraceleft}{\kern0pt}{\isacharbar}{\kern0pt}\isaconst{sri{\isacharunderscore}{\kern0pt}host{\isachardot}{\kern0pt}sri{\isacharunderscore}{\kern0pt}cfix}\ {\isadigit{1}}{\isadigit{0}}\ \isactrlbold N{\isacharbar}{\kern0pt}{\isacharbraceright}{\kern0pt}\ {\isacharparenleft}{\kern0pt}\isactrlbold {\isadigit{0}}\ \isactrlbold {\isacharequal}{\kern0pt}\ \isactrlbold n{\isadigit{1}}{\isacharparenright}{\kern0pt}}%
}%
\SNIP{SIGA-Paper-Statements:context:rga+37-0}{%
\isakeywordONE{context}\isamarkupfalse%
\ rga%
}%
\SNIP{SIGA-Paper-Statements:thm:stuE-def-0}{%
\isakeywordONE{thm}\isamarkupfalse%
\ stuE{\isacharunderscore}{\kern0pt}def%
\isanewline%
}%
\SNIP{SIGA-Paper-Statements:thm:stuE-def-1}{%
\isa{\isaconst{stuE}\ {\isasymequiv}\ {\isacharbraceleft}{\kern0pt}\isabound{k}{\isachardot}{\kern0pt}\ {\isadigit{1}}{\isadigit{0}}\ {\isasymle}\ \isabound{k}{\isacharbraceright}{\kern0pt}}%
}%
\SNIP{SIGA-Paper-Statements:thm:stu-E-Union-0}{%
\isakeywordONE{thm}\isamarkupfalse%
\ stu{\isacharunderscore}{\kern0pt}E{\isacharunderscore}{\kern0pt}Union%
\isanewline%
}%
\SNIP{SIGA-Paper-Statements:thm:stu-E-Union-1}{%
\isa{\isaconst{stuE}\ {\isacharequal}{\kern0pt}\ {\isasymUnion}\ {\isacharparenleft}{\kern0pt}\isaconst{stwE}\ {\isacharbackquote}{\kern0pt}\ \isactrlbold {\isasymnat}{\isacharparenright}{\kern0pt}}%
}%
\SNIP{SIGA-Paper-Statements:thm:stu-E-infinite-0}{%
\isakeywordONE{thm}\isamarkupfalse%
\ stu{\isacharunderscore}{\kern0pt}E{\isacharunderscore}{\kern0pt}infinite
}%
\SNIP{SIGA-Paper-Statements:thm:stu-tab-lv-0}{%
\isakeywordONE{thm}\isamarkupfalse%
\ stu{\isacharunderscore}{\kern0pt}tab{\isacharunderscore}{\kern0pt}lv%
\isanewline%
}%
\SNIP{SIGA-Paper-Statements:thm:stu-tab-lv-1}{%
\isa{\isaconst{sri{\isacharunderscore}{\kern0pt}tab{\isacharunderscore}{\kern0pt}lv}\ \isaconst{sri{\isacharunderscore}{\kern0pt}nlt}\ \isaconst{sri{\isacharunderscore}{\kern0pt}nR}\ \isaconst{stuE}\ \isaconst{stwAr}\ \isaconst{stwLv}\ \isaconst{stwAnte}}%
}%
\SNIP{SIGA-Paper-Statements:thm:stu-tab-0}{%
\isakeywordONE{thm}\isamarkupfalse%
\ stu{\isacharunderscore}{\kern0pt}tab%
\isanewline%
}%
\SNIP{SIGA-Paper-Statements:thm:stu-tab-1}{%
\isa{\isaconst{sri{\isacharunderscore}{\kern0pt}tab}\ \isaconst{sri{\isacharunderscore}{\kern0pt}nlt}\ \isaconst{sri{\isacharunderscore}{\kern0pt}nR}\ \isaconst{stuE}\ \isaconst{stwAr}\ \isaconst{stwLv}\ \isaconst{stwAnte}}%
}%
\SNIP{SIGA-Paper-Statements:thm:stu-sound-0}{%
\isakeywordONE{thm}\isamarkupfalse%
\ stu{\isacharunderscore}{\kern0pt}sound%
\isanewline%
}%
\SNIP{SIGA-Paper-Statements:thm:stu-sound-1}{%
\isa{\isaconst{sri{\isacharunderscore}{\kern0pt}sound}\ \isaconst{sri{\isacharunderscore}{\kern0pt}nlt}\ \isaconst{sri{\isacharunderscore}{\kern0pt}nR}\ \isaconst{stuE}\ \isaconst{stwAr}\ \isaconst{stwLv}\ \isaconst{stwAnte}\ {\isacharparenleft}{\kern0pt}\isaconst{sri{\isacharunderscore}{\kern0pt}tab{\isachardot}{\kern0pt}sgf{\isacharunderscore}{\kern0pt}gfix}\ \isaconst{stuE}\ \isaconst{stwAr}{\isacharparenright}{\kern0pt}}%
}%
\SNIP{SIGA-Paper-Statements:thm:stu-consistent-0}{%
\isakeywordONE{thm}\isamarkupfalse%
\ stu{\isacharunderscore}{\kern0pt}consistent%
\isanewline%
}%
\SNIP{SIGA-Paper-Statements:thm:stu-consistent-1}{%
\isa{{\isasymnot}\ \isaconst{prf{\isacharunderscore}{\kern0pt}derives{\isachardot}{\kern0pt}entails}\ {\isacharparenleft}{\kern0pt}\isaconst{sri{\isacharunderscore}{\kern0pt}host{\isachardot}{\kern0pt}sri{\isacharunderscore}{\kern0pt}derives}\ \isaconst{stuE}\ \isaconst{stwAr}\ \isaconst{stwAnte}\ {\isacharparenleft}{\kern0pt}\isaconst{sri{\isacharunderscore}{\kern0pt}tab{\isachardot}{\kern0pt}sgf{\isacharunderscore}{\kern0pt}gfix}\ \isaconst{stuE}\ \isaconst{stwAr}{\isacharparenright}{\kern0pt}\ {\isacharparenleft}{\kern0pt}{\isasymlambda}{\isacharunderscore}{\kern0pt}\ {\isacharunderscore}{\kern0pt}{\isachardot}{\kern0pt}\ {\isacharbrackleft}{\kern0pt}{\isacharbrackright}{\kern0pt}{\isacharparenright}{\kern0pt}{\isacharparenright}{\kern0pt}\ {\isasymemptyset}\ {\isacharparenleft}{\kern0pt}\isactrlbold {\isadigit{0}}\ \isactrlbold {\isacharequal}{\kern0pt}\ \isactrlbold n\isaconst{Suc}\ {\isadigit{0}}{\isacharparenright}{\kern0pt}}%
}%
\SNIP{SIGA-Paper-Statements:thm:stu-incl-0}{%
\isakeywordONE{thm}\isamarkupfalse%
\ stu{\isacharunderscore}{\kern0pt}incl%
\isanewline%
}%
\SNIP{SIGA-Paper-Statements:thm:stu-incl-1}{%
\isa{{\isasymforall}\isabound{P}\ \isabound{{\isasymGamma}}\ \isabound{c}{\isachardot}{\kern0pt}\ \isaconst{sri{\isacharunderscore}{\kern0pt}host{\isachardot}{\kern0pt}sri{\isacharunderscore}{\kern0pt}derives}\ {\isacharparenleft}{\kern0pt}\isaconst{stwE}\ \isavar{n}{\isacharparenright}{\kern0pt}\ \isaconst{stwAr}\ \isaconst{stwAnte}\ {\isacharparenleft}{\kern0pt}\isaconst{sri{\isacharunderscore}{\kern0pt}tab{\isachardot}{\kern0pt}sgf{\isacharunderscore}{\kern0pt}gfix}\ {\isacharparenleft}{\kern0pt}\isaconst{stwE}\ \isavar{n}{\isacharparenright}{\kern0pt}\ \isaconst{stwAr}{\isacharparenright}{\kern0pt}\ {\isacharparenleft}{\kern0pt}{\isasymlambda}{\isacharunderscore}{\kern0pt}\ {\isacharunderscore}{\kern0pt}{\isachardot}{\kern0pt}\ {\isacharbrackleft}{\kern0pt}{\isacharbrackright}{\kern0pt}{\isacharparenright}{\kern0pt}\ \isabound{P}\ \isabound{{\isasymGamma}}\ \isabound{c}\ {\isasymlongrightarrow}\ \isaconst{sri{\isacharunderscore}{\kern0pt}host{\isachardot}{\kern0pt}sri{\isacharunderscore}{\kern0pt}derives}\ \isaconst{stuE}\ \isaconst{stwAr}\ \isaconst{stwAnte}\ {\isacharparenleft}{\kern0pt}\isaconst{sri{\isacharunderscore}{\kern0pt}tab{\isachardot}{\kern0pt}sgf{\isacharunderscore}{\kern0pt}gfix}\ \isaconst{stuE}\ \isaconst{stwAr}{\isacharparenright}{\kern0pt}\ {\isacharparenleft}{\kern0pt}{\isasymlambda}{\isacharunderscore}{\kern0pt}\ {\isacharunderscore}{\kern0pt}{\isachardot}{\kern0pt}\ {\isacharbrackleft}{\kern0pt}{\isacharbrackright}{\kern0pt}{\isacharparenright}{\kern0pt}\ \isabound{P}\ \isabound{{\isasymGamma}}\ \isabound{c}}%
}%
\SNIP{SIGA-Paper-Statements:thm:stu-incl-entails-0}{%
\isakeywordONE{thm}\isamarkupfalse%
\ stu{\isacharunderscore}{\kern0pt}incl{\isacharunderscore}{\kern0pt}entails%
\isanewline%
}%
\SNIP{SIGA-Paper-Statements:thm:stu-incl-entails-1}{%
\isa{{\isasymforall}\isabound{{\isasymGamma}}\ \isabound{c}{\isachardot}{\kern0pt}\ \isaconst{prf{\isacharunderscore}{\kern0pt}derives{\isachardot}{\kern0pt}entails}\ {\isacharparenleft}{\kern0pt}\isaconst{sri{\isacharunderscore}{\kern0pt}host{\isachardot}{\kern0pt}sri{\isacharunderscore}{\kern0pt}derives}\ {\isacharparenleft}{\kern0pt}\isaconst{stwE}\ \isavar{n}{\isacharparenright}{\kern0pt}\ \isaconst{stwAr}\ \isaconst{stwAnte}\ {\isacharparenleft}{\kern0pt}\isaconst{sri{\isacharunderscore}{\kern0pt}tab{\isachardot}{\kern0pt}sgf{\isacharunderscore}{\kern0pt}gfix}\ {\isacharparenleft}{\kern0pt}\isaconst{stwE}\ \isavar{n}{\isacharparenright}{\kern0pt}\ \isaconst{stwAr}{\isacharparenright}{\kern0pt}\ {\isacharparenleft}{\kern0pt}{\isasymlambda}{\isacharunderscore}{\kern0pt}\ {\isacharunderscore}{\kern0pt}{\isachardot}{\kern0pt}\ {\isacharbrackleft}{\kern0pt}{\isacharbrackright}{\kern0pt}{\isacharparenright}{\kern0pt}{\isacharparenright}{\kern0pt}\ \isabound{{\isasymGamma}}\ \isabound{c}\ {\isasymlongrightarrow}\ \isaconst{prf{\isacharunderscore}{\kern0pt}derives{\isachardot}{\kern0pt}entails}\ {\isacharparenleft}{\kern0pt}\isaconst{sri{\isacharunderscore}{\kern0pt}host{\isachardot}{\kern0pt}sri{\isacharunderscore}{\kern0pt}derives}\ \isaconst{stuE}\ \isaconst{stwAr}\ \isaconst{stwAnte}\ {\isacharparenleft}{\kern0pt}\isaconst{sri{\isacharunderscore}{\kern0pt}tab{\isachardot}{\kern0pt}sgf{\isacharunderscore}{\kern0pt}gfix}\ \isaconst{stuE}\ \isaconst{stwAr}{\isacharparenright}{\kern0pt}\ {\isacharparenleft}{\kern0pt}{\isasymlambda}{\isacharunderscore}{\kern0pt}\ {\isacharunderscore}{\kern0pt}{\isachardot}{\kern0pt}\ {\isacharbrackleft}{\kern0pt}{\isacharbrackright}{\kern0pt}{\isacharparenright}{\kern0pt}{\isacharparenright}{\kern0pt}\ \isabound{{\isasymGamma}}\ \isabound{c}}%
}%
\SNIP{SIGA-Paper-Statements:thm:stu-step-0}{%
\isakeywordONE{thm}\isamarkupfalse%
\ stu{\isacharunderscore}{\kern0pt}step%
\isanewline%
}%
\SNIP{SIGA-Paper-Statements:thm:stu-step-1}{%
\isa{\isaconst{prf{\isacharunderscore}{\kern0pt}derives{\isachardot}{\kern0pt}entails}\ {\isacharparenleft}{\kern0pt}\isaconst{sri{\isacharunderscore}{\kern0pt}host{\isachardot}{\kern0pt}sri{\isacharunderscore}{\kern0pt}derives}\ \isaconst{stuE}\ \isaconst{stwAr}\ \isaconst{stwAnte}\ {\isacharparenleft}{\kern0pt}\isaconst{sri{\isacharunderscore}{\kern0pt}tab{\isachardot}{\kern0pt}sgf{\isacharunderscore}{\kern0pt}gfix}\ \isaconst{stuE}\ \isaconst{stwAr}{\isacharparenright}{\kern0pt}\ {\isacharparenleft}{\kern0pt}{\isasymlambda}{\isacharunderscore}{\kern0pt}\ {\isacharunderscore}{\kern0pt}{\isachardot}{\kern0pt}\ {\isacharbrackleft}{\kern0pt}{\isacharbrackright}{\kern0pt}{\isacharparenright}{\kern0pt}{\isacharparenright}{\kern0pt}\ {\isasymemptyset}\ {\isacharparenleft}{\kern0pt}\isactrlbold A\ \isactrlbold {\isasymcdot}\ {\isacharparenleft}{\kern0pt}\isactrlbold {\isasymlambda}{\isacharparenleft}{\kern0pt}\isactrlbold {\isasymnot}\isaconst{iChkD}\ {\isacharparenleft}{\kern0pt}\isaconst{drvChkIdxG}\ {\isacharparenleft}{\kern0pt}\isaconst{hostL}\ {\isacharparenleft}{\kern0pt}\isaconst{finMemIdx}\ {\isacharbrackleft}{\kern0pt}{\isadigit{1}}{\isadigit{0}}{\isachardot}{\kern0pt}{\isachardot}{\kern0pt}{\isacharless}{\kern0pt}{\isadigit{1}}{\isadigit{2}}\ {\isacharplus}{\kern0pt}\ {\isadigit{2}}\ {\isacharasterisk}{\kern0pt}\ \isavar{n}{\isacharbrackright}{\kern0pt}{\isacharparenright}{\kern0pt}\ {\isacharparenleft}{\kern0pt}\isaconst{finTabIdx}\ {\isacharbrackleft}{\kern0pt}{\isadigit{1}}{\isadigit{0}}{\isachardot}{\kern0pt}{\isachardot}{\kern0pt}{\isacharless}{\kern0pt}{\isadigit{1}}{\isadigit{2}}\ {\isacharplus}{\kern0pt}\ {\isadigit{2}}\ {\isacharasterisk}{\kern0pt}\ \isavar{n}{\isacharbrackright}{\kern0pt}\ \isaconst{stwAr}{\isacharparenright}{\kern0pt}\ {\isacharparenleft}{\kern0pt}\isaconst{finTabIdx}\ {\isacharbrackleft}{\kern0pt}{\isadigit{1}}{\isadigit{0}}{\isachardot}{\kern0pt}{\isachardot}{\kern0pt}{\isacharless}{\kern0pt}{\isadigit{1}}{\isadigit{2}}\ {\isacharplus}{\kern0pt}\ {\isadigit{2}}\ {\isacharasterisk}{\kern0pt}\ \isavar{n}{\isacharbrackright}{\kern0pt}\ {\isacharparenleft}{\kern0pt}{\isasymlambda}\isabound{k}{\isachardot}{\kern0pt}\ {\isasymlbrace}\isaconst{stwAnte}\ \isabound{k}\ {\isacharparenleft}{\kern0pt}\isaconst{map}\ \isaconst{trmVar}\ {\isacharbrackleft}{\kern0pt}{\isadigit{0}}{\isachardot}{\kern0pt}{\isachardot}{\kern0pt}{\isacharless}{\kern0pt}\isaconst{stwAr}\ \isabound{k}{\isacharbrackright}{\kern0pt}{\isacharparenright}{\kern0pt}{\isasymrbrace}{\isacharparenright}{\kern0pt}{\isacharparenright}{\kern0pt}\ {\isacharparenleft}{\kern0pt}\isaconst{hostLx}\ {\isacharparenleft}{\kern0pt}\isaconst{finMemIdx}\ {\isacharbrackleft}{\kern0pt}{\isadigit{1}}{\isadigit{0}}{\isachardot}{\kern0pt}{\isachardot}{\kern0pt}{\isacharless}{\kern0pt}{\isadigit{1}}{\isadigit{2}}\ {\isacharplus}{\kern0pt}\ {\isadigit{2}}\ {\isacharasterisk}{\kern0pt}\ \isavar{n}{\isacharbrackright}{\kern0pt}{\isacharparenright}{\kern0pt}\ {\isacharparenleft}{\kern0pt}\isaconst{chkGfixXIdx}\ {\isacharparenleft}{\kern0pt}\isaconst{miG}\ {\isacharparenleft}{\kern0pt}\isaconst{finMemIdx}\ {\isacharbrackleft}{\kern0pt}{\isadigit{1}}{\isadigit{0}}{\isachardot}{\kern0pt}{\isachardot}{\kern0pt}{\isacharless}{\kern0pt}{\isadigit{1}}{\isadigit{2}}\ {\isacharplus}{\kern0pt}\ {\isadigit{2}}\ {\isacharasterisk}{\kern0pt}\ \isavar{n}{\isacharbrackright}{\kern0pt}{\isacharparenright}{\kern0pt}{\isacharparenright}{\kern0pt}\ {\isacharparenleft}{\kern0pt}\isaconst{finTabIdx}\ {\isacharbrackleft}{\kern0pt}{\isadigit{1}}{\isadigit{0}}{\isachardot}{\kern0pt}{\isachardot}{\kern0pt}{\isacharless}{\kern0pt}{\isadigit{1}}{\isadigit{2}}\ {\isacharplus}{\kern0pt}\ {\isadigit{2}}\ {\isacharasterisk}{\kern0pt}\ \isavar{n}{\isacharbrackright}{\kern0pt}\ \isaconst{stwAr}{\isacharparenright}{\kern0pt}\ {\isacharparenleft}{\kern0pt}\isaconst{wftXdIdx}\ {\isacharparenleft}{\kern0pt}\isaconst{miG}\ {\isacharparenleft}{\kern0pt}\isaconst{finMemIdx}\ {\isacharbrackleft}{\kern0pt}{\isadigit{1}}{\isadigit{0}}{\isachardot}{\kern0pt}{\isachardot}{\kern0pt}{\isacharless}{\kern0pt}{\isadigit{1}}{\isadigit{2}}\ {\isacharplus}{\kern0pt}\ {\isadigit{2}}\ {\isacharasterisk}{\kern0pt}\ \isavar{n}{\isacharbrackright}{\kern0pt}{\isacharparenright}{\kern0pt}{\isacharparenright}{\kern0pt}{\isacharparenright}{\kern0pt}{\isacharparenright}{\kern0pt}{\isacharparenright}{\kern0pt}{\isacharparenright}{\kern0pt}{\isacharparenright}{\kern0pt}\ \isactrlbold v\isactrlsub {\isadigit{0}}\ \isaconst{cEq{\isadigit{0}}{\isadigit{1}}}{\isacharparenright}{\kern0pt}{\isacharparenright}{\kern0pt}{\isacharparenright}{\kern0pt}}%
}%
\SNIP{SIGA-Paper-Statements:thm:stu-pair-0}{%
\isakeywordONE{thm}\isamarkupfalse%
\ stu{\isacharunderscore}{\kern0pt}pair%
\isanewline%
}%
\SNIP{SIGA-Paper-Statements:thm:stu-pair-1}{%
\isa{\isaconst{prf{\isacharunderscore}{\kern0pt}derives{\isachardot}{\kern0pt}entails}\ {\isacharparenleft}{\kern0pt}\isaconst{sri{\isacharunderscore}{\kern0pt}host{\isachardot}{\kern0pt}sri{\isacharunderscore}{\kern0pt}derives}\ \isaconst{stuE}\ \isaconst{stwAr}\ \isaconst{stwAnte}\ {\isacharparenleft}{\kern0pt}\isaconst{sri{\isacharunderscore}{\kern0pt}tab{\isachardot}{\kern0pt}sgf{\isacharunderscore}{\kern0pt}gfix}\ \isaconst{stuE}\ \isaconst{stwAr}{\isacharparenright}{\kern0pt}\ {\isacharparenleft}{\kern0pt}{\isasymlambda}{\isacharunderscore}{\kern0pt}\ {\isacharunderscore}{\kern0pt}{\isachardot}{\kern0pt}\ {\isacharbrackleft}{\kern0pt}{\isacharbrackright}{\kern0pt}{\isacharparenright}{\kern0pt}{\isacharparenright}{\kern0pt}\ {\isasymemptyset}\ {\isacharparenleft}{\kern0pt}\isactrlbold A\ \isactrlbold {\isasymcdot}\ {\isacharparenleft}{\kern0pt}\isactrlbold {\isasymlambda}{\isacharparenleft}{\kern0pt}\isactrlbold {\isasymnot}\isaconst{iChkD}\ {\isacharparenleft}{\kern0pt}\isaconst{drvChkIdxG}\ {\isacharparenleft}{\kern0pt}\isaconst{hostL}\ {\isacharparenleft}{\kern0pt}\isaconst{finMemIdx}\ {\isacharbrackleft}{\kern0pt}{\isadigit{1}}{\isadigit{0}}{\isachardot}{\kern0pt}{\isachardot}{\kern0pt}{\isacharless}{\kern0pt}{\isadigit{1}}{\isadigit{2}}\ {\isacharplus}{\kern0pt}\ {\isadigit{2}}\ {\isacharasterisk}{\kern0pt}\ \isavar{n}{\isacharbrackright}{\kern0pt}{\isacharparenright}{\kern0pt}\ {\isacharparenleft}{\kern0pt}\isaconst{finTabIdx}\ {\isacharbrackleft}{\kern0pt}{\isadigit{1}}{\isadigit{0}}{\isachardot}{\kern0pt}{\isachardot}{\kern0pt}{\isacharless}{\kern0pt}{\isadigit{1}}{\isadigit{2}}\ {\isacharplus}{\kern0pt}\ {\isadigit{2}}\ {\isacharasterisk}{\kern0pt}\ \isavar{n}{\isacharbrackright}{\kern0pt}\ \isaconst{stwAr}{\isacharparenright}{\kern0pt}\ {\isacharparenleft}{\kern0pt}\isaconst{finTabIdx}\ {\isacharbrackleft}{\kern0pt}{\isadigit{1}}{\isadigit{0}}{\isachardot}{\kern0pt}{\isachardot}{\kern0pt}{\isacharless}{\kern0pt}{\isadigit{1}}{\isadigit{2}}\ {\isacharplus}{\kern0pt}\ {\isadigit{2}}\ {\isacharasterisk}{\kern0pt}\ \isavar{n}{\isacharbrackright}{\kern0pt}\ {\isacharparenleft}{\kern0pt}{\isasymlambda}\isabound{k}{\isachardot}{\kern0pt}\ {\isasymlbrace}\isaconst{stwAnte}\ \isabound{k}\ {\isacharparenleft}{\kern0pt}\isaconst{map}\ \isaconst{trmVar}\ {\isacharbrackleft}{\kern0pt}{\isadigit{0}}{\isachardot}{\kern0pt}{\isachardot}{\kern0pt}{\isacharless}{\kern0pt}\isaconst{stwAr}\ \isabound{k}{\isacharbrackright}{\kern0pt}{\isacharparenright}{\kern0pt}{\isasymrbrace}{\isacharparenright}{\kern0pt}{\isacharparenright}{\kern0pt}\ {\isacharparenleft}{\kern0pt}\isaconst{hostLx}\ {\isacharparenleft}{\kern0pt}\isaconst{finMemIdx}\ {\isacharbrackleft}{\kern0pt}{\isadigit{1}}{\isadigit{0}}{\isachardot}{\kern0pt}{\isachardot}{\kern0pt}{\isacharless}{\kern0pt}{\isadigit{1}}{\isadigit{2}}\ {\isacharplus}{\kern0pt}\ {\isadigit{2}}\ {\isacharasterisk}{\kern0pt}\ \isavar{n}{\isacharbrackright}{\kern0pt}{\isacharparenright}{\kern0pt}\ {\isacharparenleft}{\kern0pt}\isaconst{chkGfixXIdx}\ {\isacharparenleft}{\kern0pt}\isaconst{miG}\ {\isacharparenleft}{\kern0pt}\isaconst{finMemIdx}\ {\isacharbrackleft}{\kern0pt}{\isadigit{1}}{\isadigit{0}}{\isachardot}{\kern0pt}{\isachardot}{\kern0pt}{\isacharless}{\kern0pt}{\isadigit{1}}{\isadigit{2}}\ {\isacharplus}{\kern0pt}\ {\isadigit{2}}\ {\isacharasterisk}{\kern0pt}\ \isavar{n}{\isacharbrackright}{\kern0pt}{\isacharparenright}{\kern0pt}{\isacharparenright}{\kern0pt}\ {\isacharparenleft}{\kern0pt}\isaconst{finTabIdx}\ {\isacharbrackleft}{\kern0pt}{\isadigit{1}}{\isadigit{0}}{\isachardot}{\kern0pt}{\isachardot}{\kern0pt}{\isacharless}{\kern0pt}{\isadigit{1}}{\isadigit{2}}\ {\isacharplus}{\kern0pt}\ {\isadigit{2}}\ {\isacharasterisk}{\kern0pt}\ \isavar{n}{\isacharbrackright}{\kern0pt}\ \isaconst{stwAr}{\isacharparenright}{\kern0pt}\ {\isacharparenleft}{\kern0pt}\isaconst{wftXdIdx}\ {\isacharparenleft}{\kern0pt}\isaconst{miG}\ {\isacharparenleft}{\kern0pt}\isaconst{finMemIdx}\ {\isacharbrackleft}{\kern0pt}{\isadigit{1}}{\isadigit{0}}{\isachardot}{\kern0pt}{\isachardot}{\kern0pt}{\isacharless}{\kern0pt}{\isadigit{1}}{\isadigit{2}}\ {\isacharplus}{\kern0pt}\ {\isadigit{2}}\ {\isacharasterisk}{\kern0pt}\ \isavar{n}{\isacharbrackright}{\kern0pt}{\isacharparenright}{\kern0pt}{\isacharparenright}{\kern0pt}{\isacharparenright}{\kern0pt}{\isacharparenright}{\kern0pt}{\isacharparenright}{\kern0pt}{\isacharparenright}{\kern0pt}{\isacharparenright}{\kern0pt}\ \isactrlbold v\isactrlsub {\isadigit{0}}\ \isaconst{cEq{\isadigit{0}}{\isadigit{1}}}{\isacharparenright}{\kern0pt}{\isacharparenright}{\kern0pt}{\isacharparenright}{\kern0pt}\ {\isasymand}\ {\isasymnot}\ \isaconst{prf{\isacharunderscore}{\kern0pt}derives{\isachardot}{\kern0pt}entails}\ {\isacharparenleft}{\kern0pt}\isaconst{sri{\isacharunderscore}{\kern0pt}host{\isachardot}{\kern0pt}sri{\isacharunderscore}{\kern0pt}derives}\ {\isacharparenleft}{\kern0pt}\isaconst{stwE}\ \isavar{n}{\isacharparenright}{\kern0pt}\ \isaconst{stwAr}\ \isaconst{stwAnte}\ {\isacharparenleft}{\kern0pt}\isaconst{sri{\isacharunderscore}{\kern0pt}tab{\isachardot}{\kern0pt}sgf{\isacharunderscore}{\kern0pt}gfix}\ {\isacharparenleft}{\kern0pt}\isaconst{stwE}\ \isavar{n}{\isacharparenright}{\kern0pt}\ \isaconst{stwAr}{\isacharparenright}{\kern0pt}\ {\isacharparenleft}{\kern0pt}{\isasymlambda}{\isacharunderscore}{\kern0pt}\ {\isacharunderscore}{\kern0pt}{\isachardot}{\kern0pt}\ {\isacharbrackleft}{\kern0pt}{\isacharbrackright}{\kern0pt}{\isacharparenright}{\kern0pt}{\isacharparenright}{\kern0pt}\ {\isasymemptyset}\ {\isacharparenleft}{\kern0pt}\isactrlbold A\ \isactrlbold {\isasymcdot}\ {\isacharparenleft}{\kern0pt}\isactrlbold {\isasymlambda}{\isacharparenleft}{\kern0pt}\isactrlbold {\isasymnot}\isaconst{iChkD}\ {\isacharparenleft}{\kern0pt}\isaconst{drvChkIdxG}\ {\isacharparenleft}{\kern0pt}\isaconst{hostL}\ {\isacharparenleft}{\kern0pt}\isaconst{finMemIdx}\ {\isacharbrackleft}{\kern0pt}{\isadigit{1}}{\isadigit{0}}{\isachardot}{\kern0pt}{\isachardot}{\kern0pt}{\isacharless}{\kern0pt}{\isadigit{1}}{\isadigit{2}}\ {\isacharplus}{\kern0pt}\ {\isadigit{2}}\ {\isacharasterisk}{\kern0pt}\ \isavar{n}{\isacharbrackright}{\kern0pt}{\isacharparenright}{\kern0pt}\ {\isacharparenleft}{\kern0pt}\isaconst{finTabIdx}\ {\isacharbrackleft}{\kern0pt}{\isadigit{1}}{\isadigit{0}}{\isachardot}{\kern0pt}{\isachardot}{\kern0pt}{\isacharless}{\kern0pt}{\isadigit{1}}{\isadigit{2}}\ {\isacharplus}{\kern0pt}\ {\isadigit{2}}\ {\isacharasterisk}{\kern0pt}\ \isavar{n}{\isacharbrackright}{\kern0pt}\ \isaconst{stwAr}{\isacharparenright}{\kern0pt}\ {\isacharparenleft}{\kern0pt}\isaconst{finTabIdx}\ {\isacharbrackleft}{\kern0pt}{\isadigit{1}}{\isadigit{0}}{\isachardot}{\kern0pt}{\isachardot}{\kern0pt}{\isacharless}{\kern0pt}{\isadigit{1}}{\isadigit{2}}\ {\isacharplus}{\kern0pt}\ {\isadigit{2}}\ {\isacharasterisk}{\kern0pt}\ \isavar{n}{\isacharbrackright}{\kern0pt}\ {\isacharparenleft}{\kern0pt}{\isasymlambda}\isabound{k}{\isachardot}{\kern0pt}\ {\isasymlbrace}\isaconst{stwAnte}\ \isabound{k}\ {\isacharparenleft}{\kern0pt}\isaconst{map}\ \isaconst{trmVar}\ {\isacharbrackleft}{\kern0pt}{\isadigit{0}}{\isachardot}{\kern0pt}{\isachardot}{\kern0pt}{\isacharless}{\kern0pt}\isaconst{stwAr}\ \isabound{k}{\isacharbrackright}{\kern0pt}{\isacharparenright}{\kern0pt}{\isasymrbrace}{\isacharparenright}{\kern0pt}{\isacharparenright}{\kern0pt}\ {\isacharparenleft}{\kern0pt}\isaconst{hostLx}\ {\isacharparenleft}{\kern0pt}\isaconst{finMemIdx}\ {\isacharbrackleft}{\kern0pt}{\isadigit{1}}{\isadigit{0}}{\isachardot}{\kern0pt}{\isachardot}{\kern0pt}{\isacharless}{\kern0pt}{\isadigit{1}}{\isadigit{2}}\ {\isacharplus}{\kern0pt}\ {\isadigit{2}}\ {\isacharasterisk}{\kern0pt}\ \isavar{n}{\isacharbrackright}{\kern0pt}{\isacharparenright}{\kern0pt}\ {\isacharparenleft}{\kern0pt}\isaconst{chkGfixXIdx}\ {\isacharparenleft}{\kern0pt}\isaconst{miG}\ {\isacharparenleft}{\kern0pt}\isaconst{finMemIdx}\ {\isacharbrackleft}{\kern0pt}{\isadigit{1}}{\isadigit{0}}{\isachardot}{\kern0pt}{\isachardot}{\kern0pt}{\isacharless}{\kern0pt}{\isadigit{1}}{\isadigit{2}}\ {\isacharplus}{\kern0pt}\ {\isadigit{2}}\ {\isacharasterisk}{\kern0pt}\ \isavar{n}{\isacharbrackright}{\kern0pt}{\isacharparenright}{\kern0pt}{\isacharparenright}{\kern0pt}\ {\isacharparenleft}{\kern0pt}\isaconst{finTabIdx}\ {\isacharbrackleft}{\kern0pt}{\isadigit{1}}{\isadigit{0}}{\isachardot}{\kern0pt}{\isachardot}{\kern0pt}{\isacharless}{\kern0pt}{\isadigit{1}}{\isadigit{2}}\ {\isacharplus}{\kern0pt}\ {\isadigit{2}}\ {\isacharasterisk}{\kern0pt}\ \isavar{n}{\isacharbrackright}{\kern0pt}\ \isaconst{stwAr}{\isacharparenright}{\kern0pt}\ {\isacharparenleft}{\kern0pt}\isaconst{wftXdIdx}\ {\isacharparenleft}{\kern0pt}\isaconst{miG}\ {\isacharparenleft}{\kern0pt}\isaconst{finMemIdx}\ {\isacharbrackleft}{\kern0pt}{\isadigit{1}}{\isadigit{0}}{\isachardot}{\kern0pt}{\isachardot}{\kern0pt}{\isacharless}{\kern0pt}{\isadigit{1}}{\isadigit{2}}\ {\isacharplus}{\kern0pt}\ {\isadigit{2}}\ {\isacharasterisk}{\kern0pt}\ \isavar{n}{\isacharbrackright}{\kern0pt}{\isacharparenright}{\kern0pt}{\isacharparenright}{\kern0pt}{\isacharparenright}{\kern0pt}{\isacharparenright}{\kern0pt}{\isacharparenright}{\kern0pt}{\isacharparenright}{\kern0pt}{\isacharparenright}{\kern0pt}\ \isactrlbold v\isactrlsub {\isadigit{0}}\ \isaconst{cEq{\isadigit{0}}{\isadigit{1}}}{\isacharparenright}{\kern0pt}{\isacharparenright}{\kern0pt}{\isacharparenright}{\kern0pt}}%
}%
\SNIP{SIGA-Paper-Statements:context:rga+38-0}{%
\isakeywordONE{context}\isamarkupfalse%
\ rga%
}%
\SNIP{SIGA-Paper-Statements:thm:sgst-body-def-0}{%
\isakeywordONE{thm}\isamarkupfalse%
\ sgst{\isacharunderscore}{\kern0pt}body{\isacharunderscore}{\kern0pt}def%
\isanewline%
}%
\SNIP{SIGA-Paper-Statements:thm:sgst-body-def-1}{%
\isa{\isaconst{sgst{\isacharunderscore}{\kern0pt}body}\ \isavar{t}\ {\isasymequiv}\ \isactrlbold {\isasymnot}\isaconst{sri{\isacharunderscore}{\kern0pt}ltR}\ \isactrlbold {\isasymcdot}\ \isactrlbold v\isactrlsub {\isadigit{0}}\ \isactrlbold {\isasymcdot}\ {\isacharparenleft}{\kern0pt}{\isasymupharpoonleft}\isavar{t}{\isacharparenright}{\kern0pt}\ \isactrlbold {\isasymor}\ \isactrlbold {\isasymnot}\isactrlbold S\ \isactrlbold v\isactrlsub {\isadigit{0}}\ \isactrlbold {\isacharequal}{\kern0pt}\ {\isasymupharpoonleft}\isavar{t}\ \isactrlbold {\isasymor}\ \isaconst{sri{\isacharunderscore}{\kern0pt}tab{\isachardot}{\kern0pt}sri{\isacharunderscore}{\kern0pt}F}\ {\isadigit{1}}{\isadigit{0}}\ {\isacharbrackleft}{\kern0pt}\isactrlbold v\isactrlsub {\isadigit{0}}{\isacharbrackright}{\kern0pt}\ {\isacharparenleft}{\kern0pt}\isactrlbold {\isadigit{0}}\ \isactrlbold {\isacharequal}{\kern0pt}\ \isactrlbold n{\isadigit{1}}{\isacharparenright}{\kern0pt}}%
}%
\SNIP{SIGA-Paper-Statements:thm:sgst-ante-def-0}{%
\isakeywordONE{thm}\isamarkupfalse%
\ sgst{\isacharunderscore}{\kern0pt}ante{\isacharunderscore}{\kern0pt}def%
\isanewline%
}%
\SNIP{SIGA-Paper-Statements:thm:sgst-ante-def-1}{%
\isa{\isaconst{sgst{\isacharunderscore}{\kern0pt}ante}\ \isavar{k}\ \isavar{ts}\ {\isasymequiv}\ \isactrlbold A\ \isactrlbold {\isasymcdot}\ {\isacharparenleft}{\kern0pt}\isactrlbold {\isasymlambda}\isaconst{sgst{\isacharunderscore}{\kern0pt}body}\ {\isacharparenleft}{\kern0pt}\isaconst{hd}\ \isavar{ts}{\isacharparenright}{\kern0pt}{\isacharparenright}{\kern0pt}}%
}%
\SNIP{SIGA-Paper-Statements:thm:sgst-tab-0}{%
\isakeywordONE{thm}\isamarkupfalse%
\ sgst{\isacharunderscore}{\kern0pt}tab%
\isanewline%
}%
\SNIP{SIGA-Paper-Statements:thm:sgst-tab-1}{%
\isa{\isaconst{sri{\isacharunderscore}{\kern0pt}tab}\ \isaconst{sri{\isacharunderscore}{\kern0pt}nlt}\ \isaconst{sri{\isacharunderscore}{\kern0pt}nR}\ {\isacharbraceleft}{\kern0pt}{\isadigit{1}}{\isadigit{0}}{\isacharbraceright}{\kern0pt}\ {\isacharparenleft}{\kern0pt}{\isasymlambda}{\isacharunderscore}{\kern0pt}{\isachardot}{\kern0pt}\ {\isadigit{1}}{\isacharparenright}{\kern0pt}\ {\isacharparenleft}{\kern0pt}{\isasymlambda}{\isacharunderscore}{\kern0pt}{\isachardot}{\kern0pt}\ {\isadigit{0}}{\isacharparenright}{\kern0pt}\ \isaconst{sgst{\isacharunderscore}{\kern0pt}ante}}%
}%
\SNIP{SIGA-Paper-Statements:thm:sgst-gd-0}{%
\isakeywordONE{thm}\isamarkupfalse%
\ sgst{\isacharunderscore}{\kern0pt}gd%
\isanewline%
}%
\SNIP{SIGA-Paper-Statements:thm:sgst-gd-1}{%
\isa{\isaconst{sri{\isacharunderscore}{\kern0pt}gd}\ \isaconst{sri{\isacharunderscore}{\kern0pt}nlt}\ \isaconst{sri{\isacharunderscore}{\kern0pt}nR}\ {\isacharbraceleft}{\kern0pt}{\isadigit{1}}{\isadigit{0}}{\isacharbraceright}{\kern0pt}\ {\isacharparenleft}{\kern0pt}{\isasymlambda}{\isacharunderscore}{\kern0pt}{\isachardot}{\kern0pt}\ {\isadigit{0}}{\isacharparenright}{\kern0pt}\ {\isacharparenleft}{\kern0pt}{\isasymlambda}{\isacharunderscore}{\kern0pt}{\isachardot}{\kern0pt}\ {\isadigit{1}}{\isacharparenright}{\kern0pt}\ {\isadigit{0}}\ \isavar{{\isasymbeta}}\ {\isacharbraceleft}{\kern0pt}{\isacharbraceright}{\kern0pt}\ {\isacharbraceleft}{\kern0pt}{\isacharbraceright}{\kern0pt}\ {\isacharparenleft}{\kern0pt}\isaconst{sgst{\isacharunderscore}{\kern0pt}ante}\ {\isadigit{1}}{\isadigit{0}}\ {\isacharbrackleft}{\kern0pt}\isactrlbold n\isavar{{\isasymbeta}}{\isacharbrackright}{\kern0pt}{\isacharparenright}{\kern0pt}}%
}%
\SNIP{SIGA-Paper-Statements:thm:sgst-sound-0}{%
\isakeywordONE{thm}\isamarkupfalse%
\ sgst{\isacharunderscore}{\kern0pt}sound%
\isanewline%
}%
\SNIP{SIGA-Paper-Statements:thm:sgst-sound-1}{%
\isa{\isaconst{sri{\isacharunderscore}{\kern0pt}sound}\ \isaconst{sri{\isacharunderscore}{\kern0pt}nlt}\ \isaconst{sri{\isacharunderscore}{\kern0pt}nR}\ {\isacharbraceleft}{\kern0pt}{\isadigit{1}}{\isadigit{0}}{\isacharbraceright}{\kern0pt}\ {\isacharparenleft}{\kern0pt}{\isasymlambda}{\isacharunderscore}{\kern0pt}{\isachardot}{\kern0pt}\ {\isadigit{1}}{\isacharparenright}{\kern0pt}\ {\isacharparenleft}{\kern0pt}{\isasymlambda}{\isacharunderscore}{\kern0pt}{\isachardot}{\kern0pt}\ {\isadigit{0}}{\isacharparenright}{\kern0pt}\ \isaconst{sgst{\isacharunderscore}{\kern0pt}ante}\ \isaconst{sri{\isacharunderscore}{\kern0pt}noX}}%
}%
\SNIP{SIGA-Paper-Statements:thm:sgst-sound-gfix-0}{%
\isakeywordONE{thm}\isamarkupfalse%
\ sgst{\isacharunderscore}{\kern0pt}sound{\isacharunderscore}{\kern0pt}gfix%
\isanewline%
}%
\SNIP{SIGA-Paper-Statements:thm:sgst-sound-gfix-1}{%
\isa{\isaconst{sri{\isacharunderscore}{\kern0pt}sound}\ \isaconst{sri{\isacharunderscore}{\kern0pt}nlt}\ \isaconst{sri{\isacharunderscore}{\kern0pt}nR}\ {\isacharbraceleft}{\kern0pt}{\isadigit{1}}{\isadigit{0}}{\isacharbraceright}{\kern0pt}\ {\isacharparenleft}{\kern0pt}{\isasymlambda}{\isacharunderscore}{\kern0pt}{\isachardot}{\kern0pt}\ {\isadigit{1}}{\isacharparenright}{\kern0pt}\ {\isacharparenleft}{\kern0pt}{\isasymlambda}{\isacharunderscore}{\kern0pt}{\isachardot}{\kern0pt}\ {\isadigit{0}}{\isacharparenright}{\kern0pt}\ \isaconst{sgst{\isacharunderscore}{\kern0pt}ante}\ {\isacharparenleft}{\kern0pt}\isaconst{sri{\isacharunderscore}{\kern0pt}tab{\isachardot}{\kern0pt}sgf{\isacharunderscore}{\kern0pt}gfix}\ {\isacharbraceleft}{\kern0pt}{\isadigit{1}}{\isadigit{0}}{\isacharbraceright}{\kern0pt}\ {\isacharparenleft}{\kern0pt}{\isasymlambda}{\isacharunderscore}{\kern0pt}{\isachardot}{\kern0pt}\ {\isadigit{1}}{\isacharparenright}{\kern0pt}{\isacharparenright}{\kern0pt}}%
}%
\SNIP{SIGA-Paper-Statements:thm:sgst-consistent-0}{%
\isakeywordONE{thm}\isamarkupfalse%
\ sgst{\isacharunderscore}{\kern0pt}consistent%
\isanewline%
}%
\SNIP{SIGA-Paper-Statements:thm:sgst-consistent-1}{%
\isa{{\isasymnot}\ \isaconst{prf{\isacharunderscore}{\kern0pt}derives{\isachardot}{\kern0pt}entails}\ {\isacharparenleft}{\kern0pt}\isaconst{sri{\isacharunderscore}{\kern0pt}host{\isachardot}{\kern0pt}sri{\isacharunderscore}{\kern0pt}derives}\ {\isacharbraceleft}{\kern0pt}{\isadigit{1}}{\isadigit{0}}{\isacharbraceright}{\kern0pt}\ {\isacharparenleft}{\kern0pt}{\isasymlambda}{\isacharunderscore}{\kern0pt}{\isachardot}{\kern0pt}\ {\isadigit{1}}{\isacharparenright}{\kern0pt}\ \isaconst{sgst{\isacharunderscore}{\kern0pt}ante}\ \isaconst{sri{\isacharunderscore}{\kern0pt}noX}\ {\isacharparenleft}{\kern0pt}{\isasymlambda}{\isacharunderscore}{\kern0pt}\ {\isacharunderscore}{\kern0pt}{\isachardot}{\kern0pt}\ {\isacharbrackleft}{\kern0pt}{\isacharbrackright}{\kern0pt}{\isacharparenright}{\kern0pt}{\isacharparenright}{\kern0pt}\ {\isasymemptyset}\ {\isacharparenleft}{\kern0pt}\isactrlbold {\isadigit{0}}\ \isactrlbold {\isacharequal}{\kern0pt}\ \isactrlbold n{\isadigit{1}}{\isacharparenright}{\kern0pt}}%
}%
\SNIP{SIGA-Paper-Statements:thm:sgst-consistent-gfix-0}{%
\isakeywordONE{thm}\isamarkupfalse%
\ sgst{\isacharunderscore}{\kern0pt}consistent{\isacharunderscore}{\kern0pt}gfix%
\isanewline%
}%
\SNIP{SIGA-Paper-Statements:thm:sgst-consistent-gfix-1}{%
\isa{{\isasymnot}\ \isaconst{prf{\isacharunderscore}{\kern0pt}derives{\isachardot}{\kern0pt}entails}\ {\isacharparenleft}{\kern0pt}\isaconst{sri{\isacharunderscore}{\kern0pt}host{\isachardot}{\kern0pt}sri{\isacharunderscore}{\kern0pt}derives}\ {\isacharbraceleft}{\kern0pt}{\isadigit{1}}{\isadigit{0}}{\isacharbraceright}{\kern0pt}\ {\isacharparenleft}{\kern0pt}{\isasymlambda}{\isacharunderscore}{\kern0pt}{\isachardot}{\kern0pt}\ {\isadigit{1}}{\isacharparenright}{\kern0pt}\ \isaconst{sgst{\isacharunderscore}{\kern0pt}ante}\ {\isacharparenleft}{\kern0pt}\isaconst{sri{\isacharunderscore}{\kern0pt}tab{\isachardot}{\kern0pt}sgf{\isacharunderscore}{\kern0pt}gfix}\ {\isacharbraceleft}{\kern0pt}{\isadigit{1}}{\isadigit{0}}{\isacharbraceright}{\kern0pt}\ {\isacharparenleft}{\kern0pt}{\isasymlambda}{\isacharunderscore}{\kern0pt}{\isachardot}{\kern0pt}\ {\isadigit{1}}{\isacharparenright}{\kern0pt}{\isacharparenright}{\kern0pt}\ {\isacharparenleft}{\kern0pt}{\isasymlambda}{\isacharunderscore}{\kern0pt}\ {\isacharunderscore}{\kern0pt}{\isachardot}{\kern0pt}\ {\isacharbrackleft}{\kern0pt}{\isacharbrackright}{\kern0pt}{\isacharparenright}{\kern0pt}{\isacharparenright}{\kern0pt}\ {\isasymemptyset}\ {\isacharparenleft}{\kern0pt}\isactrlbold {\isadigit{0}}\ \isactrlbold {\isacharequal}{\kern0pt}\ \isactrlbold n{\isadigit{1}}{\isacharparenright}{\kern0pt}}%
}%
\SNIP{SIGA-Paper-Statements:thm:sgst-F0-bot-0}{%
\isakeywordONE{thm}\isamarkupfalse%
\ sgst{\isacharunderscore}{\kern0pt}F{\isadigit{0}}{\isacharunderscore}{\kern0pt}bot%
\isanewline%
}%
\SNIP{SIGA-Paper-Statements:thm:sgst-F0-bot-1}{%
\isa{\isaconst{prf{\isacharunderscore}{\kern0pt}derives{\isachardot}{\kern0pt}entails}\ {\isacharparenleft}{\kern0pt}\isaconst{sri{\isacharunderscore}{\kern0pt}host{\isachardot}{\kern0pt}sri{\isacharunderscore}{\kern0pt}derives}\ {\isacharbraceleft}{\kern0pt}{\isadigit{1}}{\isadigit{0}}{\isacharbraceright}{\kern0pt}\ {\isacharparenleft}{\kern0pt}{\isasymlambda}{\isacharunderscore}{\kern0pt}{\isachardot}{\kern0pt}\ {\isadigit{1}}{\isacharparenright}{\kern0pt}\ \isaconst{sgst{\isacharunderscore}{\kern0pt}ante}\ {\isacharparenleft}{\kern0pt}\isaconst{sri{\isacharunderscore}{\kern0pt}tab{\isachardot}{\kern0pt}sgf{\isacharunderscore}{\kern0pt}gfix}\ {\isacharbraceleft}{\kern0pt}{\isadigit{1}}{\isadigit{0}}{\isacharbraceright}{\kern0pt}\ {\isacharparenleft}{\kern0pt}{\isasymlambda}{\isacharunderscore}{\kern0pt}{\isachardot}{\kern0pt}\ {\isadigit{1}}{\isacharparenright}{\kern0pt}{\isacharparenright}{\kern0pt}\ {\isacharparenleft}{\kern0pt}{\isasymlambda}{\isacharunderscore}{\kern0pt}\ {\isacharunderscore}{\kern0pt}{\isachardot}{\kern0pt}\ {\isacharbrackleft}{\kern0pt}{\isacharbrackright}{\kern0pt}{\isacharparenright}{\kern0pt}{\isacharparenright}{\kern0pt}\ {\isacharbraceleft}{\kern0pt}{\isacharbar}{\kern0pt}\isaconst{sri{\isacharunderscore}{\kern0pt}tab{\isachardot}{\kern0pt}sri{\isacharunderscore}{\kern0pt}F}\ {\isadigit{1}}{\isadigit{0}}\ {\isacharbrackleft}{\kern0pt}\isactrlbold {\isadigit{0}}{\isacharbrackright}{\kern0pt}\ {\isacharparenleft}{\kern0pt}\isactrlbold {\isadigit{0}}\ \isactrlbold {\isacharequal}{\kern0pt}\ \isactrlbold n{\isadigit{1}}{\isacharparenright}{\kern0pt}{\isacharbar}{\kern0pt}{\isacharbraceright}{\kern0pt}\ {\isacharparenleft}{\kern0pt}\isactrlbold {\isadigit{0}}\ \isactrlbold {\isacharequal}{\kern0pt}\ \isactrlbold n{\isadigit{1}}{\isacharparenright}{\kern0pt}}%
}%
\SNIP{SIGA-Paper-Statements:thm:sgst-F1-0}{%
\isakeywordONE{thm}\isamarkupfalse%
\ sgst{\isacharunderscore}{\kern0pt}F{\isadigit{1}}%
\isanewline%
}%
\SNIP{SIGA-Paper-Statements:thm:sgst-F1-1}{%
\isa{\isaconst{prf{\isacharunderscore}{\kern0pt}derives{\isachardot}{\kern0pt}entails}\ {\isacharparenleft}{\kern0pt}\isaconst{sri{\isacharunderscore}{\kern0pt}host{\isachardot}{\kern0pt}sri{\isacharunderscore}{\kern0pt}derives}\ {\isacharbraceleft}{\kern0pt}{\isadigit{1}}{\isadigit{0}}{\isacharbraceright}{\kern0pt}\ {\isacharparenleft}{\kern0pt}{\isasymlambda}{\isacharunderscore}{\kern0pt}{\isachardot}{\kern0pt}\ {\isadigit{1}}{\isacharparenright}{\kern0pt}\ \isaconst{sgst{\isacharunderscore}{\kern0pt}ante}\ {\isacharparenleft}{\kern0pt}\isaconst{sri{\isacharunderscore}{\kern0pt}tab{\isachardot}{\kern0pt}sgf{\isacharunderscore}{\kern0pt}gfix}\ {\isacharbraceleft}{\kern0pt}{\isadigit{1}}{\isadigit{0}}{\isacharbraceright}{\kern0pt}\ {\isacharparenleft}{\kern0pt}{\isasymlambda}{\isacharunderscore}{\kern0pt}{\isachardot}{\kern0pt}\ {\isadigit{1}}{\isacharparenright}{\kern0pt}{\isacharparenright}{\kern0pt}\ {\isacharparenleft}{\kern0pt}{\isasymlambda}{\isacharunderscore}{\kern0pt}\ {\isacharunderscore}{\kern0pt}{\isachardot}{\kern0pt}\ {\isacharbrackleft}{\kern0pt}{\isacharbrackright}{\kern0pt}{\isacharparenright}{\kern0pt}{\isacharparenright}{\kern0pt}\ {\isasymemptyset}\ {\isacharparenleft}{\kern0pt}\isaconst{sri{\isacharunderscore}{\kern0pt}tab{\isachardot}{\kern0pt}sri{\isacharunderscore}{\kern0pt}F}\ {\isadigit{1}}{\isadigit{0}}\ {\isacharbrackleft}{\kern0pt}\isactrlbold n{\isadigit{1}}{\isacharbrackright}{\kern0pt}\ {\isacharparenleft}{\kern0pt}\isactrlbold {\isadigit{0}}\ \isactrlbold {\isacharequal}{\kern0pt}\ \isactrlbold n{\isadigit{1}}{\isacharparenright}{\kern0pt}{\isacharparenright}{\kern0pt}}%
}%
\SNIP{SIGA-Paper-Statements:thm:sgst-not-from-F1-gfix-0}{%
\isakeywordONE{thm}\isamarkupfalse%
\ sgst{\isacharunderscore}{\kern0pt}not{\isacharunderscore}{\kern0pt}from{\isacharunderscore}{\kern0pt}F{\isadigit{1}}{\isacharunderscore}{\kern0pt}gfix%
\isanewline%
}%
\SNIP{SIGA-Paper-Statements:thm:sgst-not-from-F1-gfix-1}{%
\isa{{\isasymnot}\ \isaconst{prf{\isacharunderscore}{\kern0pt}derives{\isachardot}{\kern0pt}entails}\ {\isacharparenleft}{\kern0pt}\isaconst{sri{\isacharunderscore}{\kern0pt}host{\isachardot}{\kern0pt}sri{\isacharunderscore}{\kern0pt}derives}\ {\isacharbraceleft}{\kern0pt}{\isadigit{1}}{\isadigit{0}}{\isacharbraceright}{\kern0pt}\ {\isacharparenleft}{\kern0pt}{\isasymlambda}{\isacharunderscore}{\kern0pt}{\isachardot}{\kern0pt}\ {\isadigit{1}}{\isacharparenright}{\kern0pt}\ \isaconst{sgst{\isacharunderscore}{\kern0pt}ante}\ {\isacharparenleft}{\kern0pt}\isaconst{sri{\isacharunderscore}{\kern0pt}tab{\isachardot}{\kern0pt}sgf{\isacharunderscore}{\kern0pt}gfix}\ {\isacharbraceleft}{\kern0pt}{\isadigit{1}}{\isadigit{0}}{\isacharbraceright}{\kern0pt}\ {\isacharparenleft}{\kern0pt}{\isasymlambda}{\isacharunderscore}{\kern0pt}{\isachardot}{\kern0pt}\ {\isadigit{1}}{\isacharparenright}{\kern0pt}{\isacharparenright}{\kern0pt}\ {\isacharparenleft}{\kern0pt}{\isasymlambda}{\isacharunderscore}{\kern0pt}\ {\isacharunderscore}{\kern0pt}{\isachardot}{\kern0pt}\ {\isacharbrackleft}{\kern0pt}{\isacharbrackright}{\kern0pt}{\isacharparenright}{\kern0pt}{\isacharparenright}{\kern0pt}\ {\isacharbraceleft}{\kern0pt}{\isacharbar}{\kern0pt}\isaconst{sri{\isacharunderscore}{\kern0pt}tab{\isachardot}{\kern0pt}sri{\isacharunderscore}{\kern0pt}F}\ {\isadigit{1}}{\isadigit{0}}\ {\isacharbrackleft}{\kern0pt}\isactrlbold n{\isadigit{1}}{\isacharbrackright}{\kern0pt}\ {\isacharparenleft}{\kern0pt}\isactrlbold {\isadigit{0}}\ \isactrlbold {\isacharequal}{\kern0pt}\ \isactrlbold n{\isadigit{1}}{\isacharparenright}{\kern0pt}{\isacharbar}{\kern0pt}{\isacharbraceright}{\kern0pt}\ {\isacharparenleft}{\kern0pt}\isactrlbold {\isadigit{0}}\ \isactrlbold {\isacharequal}{\kern0pt}\ \isactrlbold n{\isadigit{1}}{\isacharparenright}{\kern0pt}}%
}%
\SNIP{SIGA-Paper-Statements:thm:sgst-not-F0-gfix-0}{%
\isakeywordONE{thm}\isamarkupfalse%
\ sgst{\isacharunderscore}{\kern0pt}not{\isacharunderscore}{\kern0pt}F{\isadigit{0}}{\isacharunderscore}{\kern0pt}gfix%
\isanewline%
}%
\SNIP{SIGA-Paper-Statements:thm:sgst-not-F0-gfix-1}{%
\isa{{\isasymnot}\ \isaconst{prf{\isacharunderscore}{\kern0pt}derives{\isachardot}{\kern0pt}entails}\ {\isacharparenleft}{\kern0pt}\isaconst{sri{\isacharunderscore}{\kern0pt}host{\isachardot}{\kern0pt}sri{\isacharunderscore}{\kern0pt}derives}\ {\isacharbraceleft}{\kern0pt}{\isadigit{1}}{\isadigit{0}}{\isacharbraceright}{\kern0pt}\ {\isacharparenleft}{\kern0pt}{\isasymlambda}{\isacharunderscore}{\kern0pt}{\isachardot}{\kern0pt}\ {\isadigit{1}}{\isacharparenright}{\kern0pt}\ \isaconst{sgst{\isacharunderscore}{\kern0pt}ante}\ {\isacharparenleft}{\kern0pt}\isaconst{sri{\isacharunderscore}{\kern0pt}tab{\isachardot}{\kern0pt}sgf{\isacharunderscore}{\kern0pt}gfix}\ {\isacharbraceleft}{\kern0pt}{\isadigit{1}}{\isadigit{0}}{\isacharbraceright}{\kern0pt}\ {\isacharparenleft}{\kern0pt}{\isasymlambda}{\isacharunderscore}{\kern0pt}{\isachardot}{\kern0pt}\ {\isadigit{1}}{\isacharparenright}{\kern0pt}{\isacharparenright}{\kern0pt}\ {\isacharparenleft}{\kern0pt}{\isasymlambda}{\isacharunderscore}{\kern0pt}\ {\isacharunderscore}{\kern0pt}{\isachardot}{\kern0pt}\ {\isacharbrackleft}{\kern0pt}{\isacharbrackright}{\kern0pt}{\isacharparenright}{\kern0pt}{\isacharparenright}{\kern0pt}\ {\isasymemptyset}\ {\isacharparenleft}{\kern0pt}\isaconst{sri{\isacharunderscore}{\kern0pt}tab{\isachardot}{\kern0pt}sri{\isacharunderscore}{\kern0pt}F}\ {\isadigit{1}}{\isadigit{0}}\ {\isacharbrackleft}{\kern0pt}\isactrlbold {\isadigit{0}}{\isacharbrackright}{\kern0pt}\ {\isacharparenleft}{\kern0pt}\isactrlbold {\isadigit{0}}\ \isactrlbold {\isacharequal}{\kern0pt}\ \isactrlbold n{\isadigit{1}}{\isacharparenright}{\kern0pt}{\isacharparenright}{\kern0pt}}%
}%
\SNIP{SIGA-Paper-Statements:thm:sgst-F1-noX-0}{%
\isakeywordONE{thm}\isamarkupfalse%
\ sgst{\isacharunderscore}{\kern0pt}F{\isadigit{1}}{\isacharunderscore}{\kern0pt}noX%
\isanewline%
}%
\SNIP{SIGA-Paper-Statements:thm:sgst-F1-noX-1}{%
\isa{\isaconst{prf{\isacharunderscore}{\kern0pt}derives{\isachardot}{\kern0pt}entails}\ {\isacharparenleft}{\kern0pt}\isaconst{sri{\isacharunderscore}{\kern0pt}host{\isachardot}{\kern0pt}sri{\isacharunderscore}{\kern0pt}derives}\ {\isacharbraceleft}{\kern0pt}{\isadigit{1}}{\isadigit{0}}{\isacharbraceright}{\kern0pt}\ {\isacharparenleft}{\kern0pt}{\isasymlambda}{\isacharunderscore}{\kern0pt}{\isachardot}{\kern0pt}\ {\isadigit{1}}{\isacharparenright}{\kern0pt}\ \isaconst{sgst{\isacharunderscore}{\kern0pt}ante}\ \isaconst{sri{\isacharunderscore}{\kern0pt}noX}\ {\isacharparenleft}{\kern0pt}{\isasymlambda}{\isacharunderscore}{\kern0pt}\ {\isacharunderscore}{\kern0pt}{\isachardot}{\kern0pt}\ {\isacharbrackleft}{\kern0pt}{\isacharbrackright}{\kern0pt}{\isacharparenright}{\kern0pt}{\isacharparenright}{\kern0pt}\ {\isasymemptyset}\ {\isacharparenleft}{\kern0pt}\isaconst{sri{\isacharunderscore}{\kern0pt}tab{\isachardot}{\kern0pt}sri{\isacharunderscore}{\kern0pt}F}\ {\isadigit{1}}{\isadigit{0}}\ {\isacharbrackleft}{\kern0pt}\isactrlbold n{\isadigit{1}}{\isacharbrackright}{\kern0pt}\ {\isacharparenleft}{\kern0pt}\isactrlbold {\isadigit{0}}\ \isactrlbold {\isacharequal}{\kern0pt}\ \isactrlbold n{\isadigit{1}}{\isacharparenright}{\kern0pt}{\isacharparenright}{\kern0pt}}%
}%
\SNIP{SIGA-Paper-Statements:thm:sgst-not-from-F1-noX-0}{%
\isakeywordONE{thm}\isamarkupfalse%
\ sgst{\isacharunderscore}{\kern0pt}not{\isacharunderscore}{\kern0pt}from{\isacharunderscore}{\kern0pt}F{\isadigit{1}}{\isacharunderscore}{\kern0pt}noX%
\isanewline%
}%
\SNIP{SIGA-Paper-Statements:thm:sgst-not-from-F1-noX-1}{%
\isa{{\isasymnot}\ \isaconst{prf{\isacharunderscore}{\kern0pt}derives{\isachardot}{\kern0pt}entails}\ {\isacharparenleft}{\kern0pt}\isaconst{sri{\isacharunderscore}{\kern0pt}host{\isachardot}{\kern0pt}sri{\isacharunderscore}{\kern0pt}derives}\ {\isacharbraceleft}{\kern0pt}{\isadigit{1}}{\isadigit{0}}{\isacharbraceright}{\kern0pt}\ {\isacharparenleft}{\kern0pt}{\isasymlambda}{\isacharunderscore}{\kern0pt}{\isachardot}{\kern0pt}\ {\isadigit{1}}{\isacharparenright}{\kern0pt}\ \isaconst{sgst{\isacharunderscore}{\kern0pt}ante}\ \isaconst{sri{\isacharunderscore}{\kern0pt}noX}\ {\isacharparenleft}{\kern0pt}{\isasymlambda}{\isacharunderscore}{\kern0pt}\ {\isacharunderscore}{\kern0pt}{\isachardot}{\kern0pt}\ {\isacharbrackleft}{\kern0pt}{\isacharbrackright}{\kern0pt}{\isacharparenright}{\kern0pt}{\isacharparenright}{\kern0pt}\ {\isacharbraceleft}{\kern0pt}{\isacharbar}{\kern0pt}\isaconst{sri{\isacharunderscore}{\kern0pt}tab{\isachardot}{\kern0pt}sri{\isacharunderscore}{\kern0pt}F}\ {\isadigit{1}}{\isadigit{0}}\ {\isacharbrackleft}{\kern0pt}\isactrlbold n{\isadigit{1}}{\isacharbrackright}{\kern0pt}\ {\isacharparenleft}{\kern0pt}\isactrlbold {\isadigit{0}}\ \isactrlbold {\isacharequal}{\kern0pt}\ \isactrlbold n{\isadigit{1}}{\isacharparenright}{\kern0pt}{\isacharbar}{\kern0pt}{\isacharbraceright}{\kern0pt}\ {\isacharparenleft}{\kern0pt}\isactrlbold {\isadigit{0}}\ \isactrlbold {\isacharequal}{\kern0pt}\ \isactrlbold n{\isadigit{1}}{\isacharparenright}{\kern0pt}}%
}%
\SNIP{SIGA-Paper-Statements:context:gi+7-0}{%
\isakeywordONE{context}\isamarkupfalse%
\ gi%
}%
\SNIP{SIGA-Paper-Statements:thm:gi-ConPA-0}{%
\isakeywordONE{thm}\isamarkupfalse%
\ gi{\isacharunderscore}{\kern0pt}ConPA%
\isanewline%
}%
\SNIP{SIGA-Paper-Statements:thm:gi-ConPA-1}{%
\isa{{\isasymemptyset}\ {\isasymturnstile}\ \isaconst{rga{\isachardot}{\kern0pt}ConOf}\ {\isacharparenleft}{\kern0pt}\isaconst{rga{\isachardot}{\kern0pt}pChkD}\ \isaconst{rga{\isachardot}{\kern0pt}paArIdx}{\isacharparenright}{\kern0pt}\ \isaconst{rga{\isachardot}{\kern0pt}cEq{\isadigit{0}}{\isadigit{1}}}}%
}%
\SNIP{SIGA-Paper-Statements:thm:gi-ConPA-relative-0}{%
\isakeywordONE{thm}\isamarkupfalse%
\ gi{\isacharunderscore}{\kern0pt}ConPA{\isacharunderscore}{\kern0pt}relative%
\isanewline%
}%
\SNIP{SIGA-Paper-Statements:thm:gi-ConPA-relative-1}{%
\isa{\isaconst{rga{\isachardot}{\kern0pt}pa{\isacharunderscore}{\kern0pt}derives}\ {\isacharbraceleft}{\kern0pt}{\isacharbar}{\kern0pt}{\isacharbar}{\kern0pt}{\isacharbraceright}{\kern0pt}\ {\isacharbraceleft}{\kern0pt}{\isacharbar}{\kern0pt}{\isacharbar}{\kern0pt}{\isacharbraceright}{\kern0pt}\ {\isacharparenleft}{\kern0pt}\isactrlbold {\isadigit{0}}\ \isactrlbold {\isacharequal}{\kern0pt}\ \isactrlbold n\isaconst{Suc}\ {\isadigit{0}}{\isacharparenright}{\kern0pt}\ {\isasymLongrightarrow}\ {\isasymemptyset}\ {\isasymturnstile}\ \isactrlbold {\isadigit{0}}\ \isactrlbold {\isacharequal}{\kern0pt}\ \isactrlbold n\isaconst{Suc}\ {\isadigit{0}}}%
}%
\SNIP{SIGA-Paper-Statements:context:sri-tab-re+3-0}{%
\isakeywordONE{context}\isamarkupfalse%
\ sri{\isacharunderscore}{\kern0pt}tab{\isacharunderscore}{\kern0pt}re%
}%
\SNIP{SIGA-Paper-Statements:thm:hg2-goedel2-host-0}{%
\isakeywordONE{thm}\isamarkupfalse%
\ hg{\isadigit{2}}{\isacharunderscore}{\kern0pt}goedel{\isadigit{2}}{\isacharunderscore}{\kern0pt}host%
\isanewline%
}%
\SNIP{SIGA-Paper-Statements:thm:hg2-goedel2-host-1}{%
\isa{{\isasymlbrakk}\isaconst{c{\isadigit{3}}x{\isacharunderscore}{\kern0pt}ix}\ \isafree{slt}\ \isafree{sR}\ \isafree{E}\ \isafree{ar}\ \isafree{lv}\ \isafree{ante}\ \isavar{Mi}\ \isavar{Ar}\ \isavar{Tm}{\isacharsemicolon}{\kern0pt}\ {\isasymnot}\ \isaconst{prf{\isacharunderscore}{\kern0pt}derives{\isachardot}{\kern0pt}entails}\ {\isacharparenleft}{\kern0pt}\isaconst{sri{\isacharunderscore}{\kern0pt}host{\isachardot}{\kern0pt}sri{\isacharunderscore}{\kern0pt}derives}\ \isafree{E}\ \isafree{ar}\ \isafree{ante}\ \isaconst{sgf{\isacharunderscore}{\kern0pt}gfix}\ {\isacharparenleft}{\kern0pt}{\isasymlambda}{\isacharunderscore}{\kern0pt}\ {\isacharunderscore}{\kern0pt}{\isachardot}{\kern0pt}\ {\isacharbrackleft}{\kern0pt}{\isacharbrackright}{\kern0pt}{\isacharparenright}{\kern0pt}{\isacharparenright}{\kern0pt}\ {\isasymemptyset}\ {\isacharparenleft}{\kern0pt}\isactrlbold {\isadigit{0}}\ \isactrlbold {\isacharequal}{\kern0pt}\ \isactrlbold n{\isadigit{1}}{\isacharparenright}{\kern0pt}{\isasymrbrakk}\ {\isasymLongrightarrow}\ {\isasymnot}\ \isaconst{prf{\isacharunderscore}{\kern0pt}derives{\isachardot}{\kern0pt}entails}\ {\isacharparenleft}{\kern0pt}\isaconst{sri{\isacharunderscore}{\kern0pt}host{\isachardot}{\kern0pt}sri{\isacharunderscore}{\kern0pt}derives}\ \isafree{E}\ \isafree{ar}\ \isafree{ante}\ \isaconst{sgf{\isacharunderscore}{\kern0pt}gfix}\ {\isacharparenleft}{\kern0pt}{\isasymlambda}{\isacharunderscore}{\kern0pt}\ {\isacharunderscore}{\kern0pt}{\isachardot}{\kern0pt}\ {\isacharbrackleft}{\kern0pt}{\isacharbrackright}{\kern0pt}{\isacharparenright}{\kern0pt}{\isacharparenright}{\kern0pt}\ {\isasymemptyset}\ {\isacharparenleft}{\kern0pt}\isactrlbold A\ \isactrlbold {\isasymcdot}\ {\isacharparenleft}{\kern0pt}\isactrlbold {\isasymlambda}{\isacharparenleft}{\kern0pt}\isactrlbold {\isasymnot}\isaconst{iChkD}\ {\isacharparenleft}{\kern0pt}\isaconst{drvChkIdxG}\ {\isacharparenleft}{\kern0pt}\isaconst{hostL}\ \isavar{Mi}\ \isavar{Ar}\ \isavar{Tm}\ {\isacharparenleft}{\kern0pt}\isaconst{hostLx}\ \isavar{Mi}\ {\isacharparenleft}{\kern0pt}\isaconst{chkGfixXIdx}\ {\isacharparenleft}{\kern0pt}\isaconst{miG}\ \isavar{Mi}{\isacharparenright}{\kern0pt}\ \isavar{Ar}\ {\isacharparenleft}{\kern0pt}\isaconst{wftXdIdx}\ {\isacharparenleft}{\kern0pt}\isaconst{miG}\ \isavar{Mi}{\isacharparenright}{\kern0pt}{\isacharparenright}{\kern0pt}{\isacharparenright}{\kern0pt}{\isacharparenright}{\kern0pt}{\isacharparenright}{\kern0pt}{\isacharparenright}{\kern0pt}\ \isactrlbold v\isactrlsub {\isadigit{0}}\ \isaconst{cEq{\isadigit{0}}{\isadigit{1}}}{\isacharparenright}{\kern0pt}{\isacharparenright}{\kern0pt}{\isacharparenright}{\kern0pt}}%
}%
\SNIP{SIGA-Paper-Statements:context:sri-tab+6-0}{%
\isakeywordONE{context}\isamarkupfalse%
\ sri{\isacharunderscore}{\kern0pt}tab%
}%
\SNIP{SIGA-Paper-Statements:thm:c3x-ix-fin-0}{%
\isakeywordONE{thm}\isamarkupfalse%
\ c{\isadigit{3}}x{\isacharunderscore}{\kern0pt}ix{\isacharunderscore}{\kern0pt}fin%
\isanewline%
}%
\SNIP{SIGA-Paper-Statements:thm:c3x-ix-fin-1}{%
\isa{\isaconst{set}\ \isavar{ks}\ {\isacharequal}{\kern0pt}\ \isafree{E}\ {\isasymLongrightarrow}\ \isaconst{c{\isadigit{3}}x{\isacharunderscore}{\kern0pt}ix}\ \isafree{slt}\ \isafree{sR}\ \isafree{E}\ \isafree{ar}\ \isafree{lv}\ \isafree{ante}\ {\isacharparenleft}{\kern0pt}\isaconst{finMemIdx}\ \isavar{ks}{\isacharparenright}{\kern0pt}\ {\isacharparenleft}{\kern0pt}\isaconst{finTabIdx}\ \isavar{ks}\ \isafree{ar}{\isacharparenright}{\kern0pt}\ {\isacharparenleft}{\kern0pt}\isaconst{finTabIdx}\ \isavar{ks}\ {\isacharparenleft}{\kern0pt}{\isasymlambda}\isabound{k}{\isachardot}{\kern0pt}\ {\isasymlbrace}\isafree{ante}\ \isabound{k}\ {\isacharparenleft}{\kern0pt}\isaconst{map}\ \isaconst{trmVar}\ {\isacharbrackleft}{\kern0pt}{\isadigit{0}}{\isachardot}{\kern0pt}{\isachardot}{\kern0pt}{\isacharless}{\kern0pt}\isafree{ar}\ \isabound{k}{\isacharbrackright}{\kern0pt}{\isacharparenright}{\kern0pt}{\isasymrbrace}{\isacharparenright}{\kern0pt}{\isacharparenright}{\kern0pt}}%
}%
\SNIP{SIGA-Paper-Statements:context:sri-host+6-0}{%
\isakeywordONE{context}\isamarkupfalse%
\ sri{\isacharunderscore}{\kern0pt}host%
}%
\SNIP{SIGA-Paper-Statements:thm:sri-entails-sub0-0}{%
\isakeywordONE{thm}\isamarkupfalse%
\ sri{\isacharunderscore}{\kern0pt}entails{\isacharunderscore}{\kern0pt}sub{\isadigit{0}}%
\isanewline%
}%
\SNIP{SIGA-Paper-Statements:thm:sri-entails-sub0-1}{%
\isa{\isaconst{prf{\isacharunderscore}{\kern0pt}derives{\isachardot}{\kern0pt}entails}\ {\isacharparenleft}{\kern0pt}\isaconst{sri{\isacharunderscore}{\kern0pt}host{\isachardot}{\kern0pt}sri{\isacharunderscore}{\kern0pt}derives}\ \isafree{E}\ \isafree{ar}\ \isafree{ante}\ \isafree{X}\ \isavar{b}{\isacharparenright}{\kern0pt}\ \isavar{{\isasymGamma}}\ \isavar{c}\ {\isasymLongrightarrow}\ \isaconst{prf{\isacharunderscore}{\kern0pt}derives{\isachardot}{\kern0pt}entails}\ {\isacharparenleft}{\kern0pt}\isaconst{sri{\isacharunderscore}{\kern0pt}host{\isachardot}{\kern0pt}sri{\isacharunderscore}{\kern0pt}derives}\ \isafree{E}\ \isafree{ar}\ \isafree{ante}\ \isafree{X}\ {\isacharparenleft}{\kern0pt}{\isasymlambda}{\isacharunderscore}{\kern0pt}\ {\isacharunderscore}{\kern0pt}{\isachardot}{\kern0pt}\ {\isacharbrackleft}{\kern0pt}{\isacharbrackright}{\kern0pt}{\isacharparenright}{\kern0pt}{\isacharparenright}{\kern0pt}\ \isavar{{\isasymGamma}}\ \isavar{c}}%
}%
\SNIP{SIGA-Paper-Statements:context:sri-sound+1-0}{%
\isakeywordONE{context}\isamarkupfalse%
\ sri{\isacharunderscore}{\kern0pt}sound%
}%
\SNIP{SIGA-Paper-Statements:thm:sri-ent-sound-at-0}{%
\isakeywordONE{thm}\isamarkupfalse%
\ sri{\isacharunderscore}{\kern0pt}ent{\isacharunderscore}{\kern0pt}sound{\isacharunderscore}{\kern0pt}at%
\isanewline%
}%
\SNIP{SIGA-Paper-Statements:thm:sri-ent-sound-at-1}{%
\isa{{\isasymlbrakk}\isaconst{prf{\isacharunderscore}{\kern0pt}derives{\isachardot}{\kern0pt}entails}\ {\isacharparenleft}{\kern0pt}\isaconst{sri{\isacharunderscore}{\kern0pt}host{\isachardot}{\kern0pt}sri{\isacharunderscore}{\kern0pt}derives}\ \isafree{E}\ \isafree{ar}\ \isafree{ante}\ \isafree{X}\ \isavar{b}{\isacharparenright}{\kern0pt}\ \isavar{H}\ \isavar{c}{\isacharsemicolon}{\kern0pt}\ \isaconst{wfcW}\ {\isacharparenleft}{\kern0pt}\isaconst{wftx}\ \isafree{E}{\isacharparenright}{\kern0pt}\ \isavar{H}{\isasymrbrakk}\ {\isasymLongrightarrow}\ \isaconst{sri{\isacharunderscore}{\kern0pt}owsjt}\ \isavar{H}\ \isavar{c}}%
}%
\SNIP{SIGA-Paper-Statements:context:rga+39-0}{%
\isakeywordONE{context}\isamarkupfalse%
\ rga%
}%
\SNIP{SIGA-Paper-Statements:thm:cmp-eq-num-0}{%
\isakeywordONE{thm}\isamarkupfalse%
\ cmp{\isacharunderscore}{\kern0pt}eq{\isacharunderscore}{\kern0pt}num%
\isanewline%
}%
\SNIP{SIGA-Paper-Statements:thm:cmp-eq-num-1}{%
\isa{{\isasymemptyset}\ {\isasymturnstile}\ \isaconst{cmp}\ \isavar{f}\ \isactrlbold {\isasymcdot}\ {\isacharparenleft}{\kern0pt}\isactrlbold n\isavar{x}{\isacharparenright}{\kern0pt}\ \isactrlbold {\isasymcdot}\ {\isacharparenleft}{\kern0pt}\isactrlbold n\isavar{y}{\isacharparenright}{\kern0pt}\ \isactrlbold {\isacharequal}{\kern0pt}\ \isactrlbold n\isaconst{pr{\isadigit{2}}fi}\ \isavar{f}\ \isavar{x}\ \isavar{y}}%
}%
\SNIP{SIGA-Paper-Statements:thm:iWft-closed-0}{%
\isakeywordONE{thm}\isamarkupfalse%
\ iWft{\isacharunderscore}{\kern0pt}closed%
\isanewline%
}%
\SNIP{SIGA-Paper-Statements:thm:iWft-closed-1}{%
\isa{{\isasymemptyset}\ {\isasymturnstile}\ \isaconst{iWft}\ {\isacharparenleft}{\kern0pt}\isactrlbold n{\isasymlbrace}\isavar{t}{\isasymrbrace}{\isacharparenright}{\kern0pt}\ \isactrlbold {\isacharequal}{\kern0pt}\ \isactrlbold n{\isasymlbrace}\isaconst{wft}\ \isavar{t}{\isasymrbrace}}%
}%
\SNIP{SIGA-Paper-Statements:context:rga+40-0}{%
\isakeywordONE{context}\isamarkupfalse%
\ rga%
}%
\SNIP{SIGA-Paper-Statements:thm:sgsi-bodyS-def-0}{%
\isakeywordONE{thm}\isamarkupfalse%
\ sgsi{\isacharunderscore}{\kern0pt}bodyS{\isacharunderscore}{\kern0pt}def%
\isanewline%
}%
\SNIP{SIGA-Paper-Statements:thm:sgsi-bodyS-def-1}{%
\isa{\isaconst{sgsi{\isacharunderscore}{\kern0pt}bodyS}\ \isavar{c}\ \isavar{t}\ {\isasymequiv}\ \isactrlbold {\isasymnot}\isaconst{sri{\isacharunderscore}{\kern0pt}ltR}\ \isactrlbold {\isasymcdot}\ \isactrlbold v\isactrlsub {\isadigit{0}}\ \isactrlbold {\isasymcdot}\ {\isacharparenleft}{\kern0pt}{\isasymupharpoonleft}\isavar{t}{\isacharparenright}{\kern0pt}\ \isactrlbold {\isasymor}\ \isactrlbold {\isasymnot}\isactrlbold S\ \isactrlbold v\isactrlsub {\isadigit{0}}\ \isactrlbold {\isacharequal}{\kern0pt}\ {\isasymupharpoonleft}\isavar{t}\ \isactrlbold {\isasymor}\ \isavar{c}}%
}%
\SNIP{SIGA-Paper-Statements:thm:sgsi-anteS-def-0}{%
\isakeywordONE{thm}\isamarkupfalse%
\ sgsi{\isacharunderscore}{\kern0pt}anteS{\isacharunderscore}{\kern0pt}def%
\isanewline%
}%
\SNIP{SIGA-Paper-Statements:thm:sgsi-anteS-def-1}{%
\isa{\isaconst{sgsi{\isacharunderscore}{\kern0pt}anteS}\ \isavar{c}\ \isavar{t}\ {\isasymequiv}\ \isactrlbold A\ \isactrlbold {\isasymcdot}\ {\isacharparenleft}{\kern0pt}\isactrlbold {\isasymlambda}\isaconst{sgsi{\isacharunderscore}{\kern0pt}bodyS}\ \isavar{c}\ \isavar{t}{\isacharparenright}{\kern0pt}}%
}%
\SNIP{SIGA-Paper-Statements:thm:sgsi-S-def-0}{%
\isakeywordONE{thm}\isamarkupfalse%
\ sgsi{\isacharunderscore}{\kern0pt}S{\isacharunderscore}{\kern0pt}def%
\isanewline%
}%
\SNIP{SIGA-Paper-Statements:thm:sgsi-S-def-1}{%
\isa{\isaconst{sgsi{\isacharunderscore}{\kern0pt}S}\ {\isasymequiv}\ \isactrlbold {\isasymnot}\isactrlbold v\isactrlsub {\isadigit{0}}\ \isactrlbold {\isacharequal}{\kern0pt}\ \isactrlbold n{\isadigit{1}}}%
}%
\SNIP{SIGA-Paper-Statements:thm:sgsi-S0-def-0}{%
\isakeywordONE{thm}\isamarkupfalse%
\ sgsi{\isacharunderscore}{\kern0pt}S{\isadigit{0}}{\isacharunderscore}{\kern0pt}def%
\isanewline%
}%
\SNIP{SIGA-Paper-Statements:thm:sgsi-S0-def-1}{%
\isa{\isaconst{sgsi{\isacharunderscore}{\kern0pt}S{\isadigit{0}}}\ {\isasymequiv}\ \isactrlbold {\isasymnot}\isactrlbold v\isactrlsub {\isadigit{0}}\ \isactrlbold {\isacharequal}{\kern0pt}\ \isactrlbold {\isadigit{0}}}%
}%
\SNIP{SIGA-Paper-Statements:thm:sgsi-ante-inst-0}{%
\isakeywordONE{thm}\isamarkupfalse%
\ sgsi{\isacharunderscore}{\kern0pt}ante{\isacharunderscore}{\kern0pt}inst%
\isanewline%
}%
\SNIP{SIGA-Paper-Statements:thm:sgsi-ante-inst-1}{%
\isa{\isaconst{sgsi{\isacharunderscore}{\kern0pt}anteS}\ {\isacharparenleft}{\kern0pt}\isaconst{sri{\isacharunderscore}{\kern0pt}tab{\isachardot}{\kern0pt}sri{\isacharunderscore}{\kern0pt}F}\ {\isadigit{1}}{\isadigit{0}}\ {\isacharbrackleft}{\kern0pt}\isactrlbold v\isactrlsub {\isadigit{0}}{\isacharbrackright}{\kern0pt}\ {\isacharparenleft}{\kern0pt}\isactrlbold {\isadigit{0}}\ \isactrlbold {\isacharequal}{\kern0pt}\ \isactrlbold n{\isadigit{1}}{\isacharparenright}{\kern0pt}{\isacharparenright}{\kern0pt}\ \isavar{t}\ {\isacharequal}{\kern0pt}\ \isaconst{sgst{\isacharunderscore}{\kern0pt}ante}\ \isavar{k}\ {\isacharbrackleft}{\kern0pt}\isavar{t}{\isacharbrackright}{\kern0pt}}%
}%
\SNIP{SIGA-Paper-Statements:context:sri-tab+7-0}{%
\isakeywordONE{context}\isamarkupfalse%
\ sri{\isacharunderscore}{\kern0pt}tab%
}%
\SNIP{SIGA-Paper-Statements:thm:sgsi-indI-0}{%
\isakeywordONE{thm}\isamarkupfalse%
\ sgsi{\isacharunderscore}{\kern0pt}indI%
\isanewline%
}%
\SNIP{SIGA-Paper-Statements:thm:sgsi-indI-1}{%
\isa{{\isasymlbrakk}\isavar{P}\ {\isasymC}{\isasymlbrakk}\isavar{{\isasymGamma}}\ {\isasymturnstile}\ \isaconst{sri{\isacharunderscore}{\kern0pt}F}\ {\isadigit{1}}{\isadigit{0}}\ {\isacharbrackleft}{\kern0pt}\isavar{t}{\isacharbrackright}{\kern0pt}\ {\isacharparenleft}{\kern0pt}\isactrlbold {\isadigit{0}}\ \isactrlbold {\isacharequal}{\kern0pt}\ \isactrlbold n{\isadigit{1}}{\isacharparenright}{\kern0pt}{\isasymrbrakk}{\isacharsemicolon}{\kern0pt}\ \isavar{P}\ {\isasymC}{\isasymlbrakk}\isavar{{\isasymGamma}}\ {\isasymturnstile}\ \isavar{t}\ \isactrlbold N{\isasymrbrakk}{\isacharsemicolon}{\kern0pt}\ \isavar{P}\ {\isasymC}{\isasymlbrakk}\isaconst{trmVar}\ \isavar{i}\ \isactrlbold N\ {\isasymtriangleright}\ \isactrlbold {\isasymnot}\isaconst{sgsi{\isacharunderscore}{\kern0pt}anteS}\ \isavar{c}\ {\isacharparenleft}{\kern0pt}\isaconst{trmVar}\ \isavar{i}{\isacharparenright}{\kern0pt}\ {\isasymtriangleright}\ {\isasymemptyset}\ {\isasymturnstile}\ \isaconst{bsub}\ {\isacharparenleft}{\kern0pt}\isaconst{trmVar}\ \isavar{i}{\isacharparenright}{\kern0pt}\ \isavar{c}{\isasymrbrakk}{\isacharsemicolon}{\kern0pt}\ \isaconst{wftx}\ \isafree{E}\ \isavar{c}{\isacharsemicolon}{\kern0pt}\ \isaconst{Syntax{\isacharunderscore}{\kern0pt}Term{\isachardot}{\kern0pt}closed}\ {\isacharparenleft}{\kern0pt}\isactrlbold {\isasymlambda}\isavar{c}{\isacharparenright}{\kern0pt}{\isasymrbrakk}\ {\isasymLongrightarrow}\ \isaconst{sgsi{\isacharunderscore}{\kern0pt}ind}\ \isavar{P}\ \isavar{{\isasymGamma}}\ {\isacharparenleft}{\kern0pt}\isaconst{bsub}\ \isavar{t}\ \isavar{c}{\isacharparenright}{\kern0pt}}%
}%
\SNIP{SIGA-Paper-Statements:context:rga+41-0}{%
\isakeywordONE{context}\isamarkupfalse%
\ rga%
}%
\SNIP{SIGA-Paper-Statements:thm:sgsi-Xg-def-0}{%
\isakeywordONE{thm}\isamarkupfalse%
\ sgsi{\isacharunderscore}{\kern0pt}Xg{\isacharunderscore}{\kern0pt}def%
\isanewline%
}%
\SNIP{SIGA-Paper-Statements:thm:sgsi-Xg-def-1}{%
\isa{\isaconst{sgsi{\isacharunderscore}{\kern0pt}Xg}\ \isavar{P}\ \isavar{{\isasymGamma}}\ \isavar{c}\ {\isasymequiv}\ \isaconst{sri{\isacharunderscore}{\kern0pt}tab{\isachardot}{\kern0pt}sgf{\isacharunderscore}{\kern0pt}gfix}\ {\isacharbraceleft}{\kern0pt}{\isadigit{1}}{\isadigit{0}}{\isacharbraceright}{\kern0pt}\ {\isacharparenleft}{\kern0pt}{\isasymlambda}{\isacharunderscore}{\kern0pt}{\isachardot}{\kern0pt}\ {\isadigit{1}}{\isacharparenright}{\kern0pt}\ \isavar{P}\ \isavar{{\isasymGamma}}\ \isavar{c}\ {\isasymor}\ \isaconst{sri{\isacharunderscore}{\kern0pt}tab{\isachardot}{\kern0pt}sgsi{\isacharunderscore}{\kern0pt}ind}\ {\isacharbraceleft}{\kern0pt}{\isadigit{1}}{\isadigit{0}}{\isacharbraceright}{\kern0pt}\ \isavar{P}\ \isavar{{\isasymGamma}}\ \isavar{c}}%
}%
\SNIP{SIGA-Paper-Statements:thm:sgsi-Xn-def-0}{%
\isakeywordONE{thm}\isamarkupfalse%
\ sgsi{\isacharunderscore}{\kern0pt}Xn{\isacharunderscore}{\kern0pt}def%
\isanewline%
}%
\SNIP{SIGA-Paper-Statements:thm:sgsi-Xn-def-1}{%
\isa{\isaconst{sgsi{\isacharunderscore}{\kern0pt}Xn}\ \isavar{P}\ \isavar{{\isasymGamma}}\ \isavar{c}\ {\isasymequiv}\ \isaconst{sri{\isacharunderscore}{\kern0pt}tab{\isachardot}{\kern0pt}sgsi{\isacharunderscore}{\kern0pt}ind}\ {\isacharbraceleft}{\kern0pt}{\isadigit{1}}{\isadigit{0}}{\isacharbraceright}{\kern0pt}\ \isavar{P}\ \isavar{{\isasymGamma}}\ \isavar{c}}%
}%
\SNIP{SIGA-Paper-Statements:thm:sgsi-rows-g-0}{%
\isakeywordONE{thm}\isamarkupfalse%
\ sgsi{\isacharunderscore}{\kern0pt}rows{\isacharunderscore}{\kern0pt}g%
\isanewline%
}%
\SNIP{SIGA-Paper-Statements:thm:sgsi-rows-g-1}{%
\isa{\isaconst{sri{\isacharunderscore}{\kern0pt}host{\isachardot}{\kern0pt}sri{\isacharunderscore}{\kern0pt}derives}\ {\isacharbraceleft}{\kern0pt}{\isadigit{1}}{\isadigit{0}}{\isacharbraceright}{\kern0pt}\ {\isacharparenleft}{\kern0pt}{\isasymlambda}{\isacharunderscore}{\kern0pt}{\isachardot}{\kern0pt}\ {\isadigit{1}}{\isacharparenright}{\kern0pt}\ \isaconst{sgst{\isacharunderscore}{\kern0pt}ante}\ \isaconst{sgsi{\isacharunderscore}{\kern0pt}Xg}\ \isavar{b}\ \isavar{P}\ \isavar{{\isasymGamma}}\ \isavar{c}\ {\isacharequal}{\kern0pt}\ {\isacharparenleft}{\kern0pt}\isaconst{sri{\isacharunderscore}{\kern0pt}host{\isachardot}{\kern0pt}sri{\isacharunderscore}{\kern0pt}derives}\ {\isacharbraceleft}{\kern0pt}{\isadigit{1}}{\isadigit{0}}{\isacharbraceright}{\kern0pt}\ {\isacharparenleft}{\kern0pt}{\isasymlambda}{\isacharunderscore}{\kern0pt}{\isachardot}{\kern0pt}\ {\isadigit{1}}{\isacharparenright}{\kern0pt}\ \isaconst{sgst{\isacharunderscore}{\kern0pt}ante}\ {\isacharparenleft}{\kern0pt}\isaconst{sri{\isacharunderscore}{\kern0pt}tab{\isachardot}{\kern0pt}sgf{\isacharunderscore}{\kern0pt}gfix}\ {\isacharbraceleft}{\kern0pt}{\isadigit{1}}{\isadigit{0}}{\isacharbraceright}{\kern0pt}\ {\isacharparenleft}{\kern0pt}{\isasymlambda}{\isacharunderscore}{\kern0pt}{\isachardot}{\kern0pt}\ {\isadigit{1}}{\isacharparenright}{\kern0pt}{\isacharparenright}{\kern0pt}\ \isavar{b}\ \isavar{P}\ \isavar{{\isasymGamma}}\ \isavar{c}\ {\isasymor}\ \isaconst{sri{\isacharunderscore}{\kern0pt}tab{\isachardot}{\kern0pt}sgsi{\isacharunderscore}{\kern0pt}ind}\ {\isacharbraceleft}{\kern0pt}{\isadigit{1}}{\isadigit{0}}{\isacharbraceright}{\kern0pt}\ \isavar{P}\ \isavar{{\isasymGamma}}\ \isavar{c}{\isacharparenright}{\kern0pt}}%
}%
\SNIP{SIGA-Paper-Statements:thm:sgsi-rows-n-0}{%
\isakeywordONE{thm}\isamarkupfalse%
\ sgsi{\isacharunderscore}{\kern0pt}rows{\isacharunderscore}{\kern0pt}n%
\isanewline%
}%
\SNIP{SIGA-Paper-Statements:thm:sgsi-rows-n-1}{%
\isa{\isaconst{sri{\isacharunderscore}{\kern0pt}host{\isachardot}{\kern0pt}sri{\isacharunderscore}{\kern0pt}derives}\ {\isacharbraceleft}{\kern0pt}{\isadigit{1}}{\isadigit{0}}{\isacharbraceright}{\kern0pt}\ {\isacharparenleft}{\kern0pt}{\isasymlambda}{\isacharunderscore}{\kern0pt}{\isachardot}{\kern0pt}\ {\isadigit{1}}{\isacharparenright}{\kern0pt}\ \isaconst{sgst{\isacharunderscore}{\kern0pt}ante}\ \isaconst{sgsi{\isacharunderscore}{\kern0pt}Xn}\ \isavar{b}\ \isavar{P}\ \isavar{{\isasymGamma}}\ \isavar{c}\ {\isacharequal}{\kern0pt}\ {\isacharparenleft}{\kern0pt}\isaconst{sri{\isacharunderscore}{\kern0pt}host{\isachardot}{\kern0pt}sri{\isacharunderscore}{\kern0pt}derives}\ {\isacharbraceleft}{\kern0pt}{\isadigit{1}}{\isadigit{0}}{\isacharbraceright}{\kern0pt}\ {\isacharparenleft}{\kern0pt}{\isasymlambda}{\isacharunderscore}{\kern0pt}{\isachardot}{\kern0pt}\ {\isadigit{1}}{\isacharparenright}{\kern0pt}\ \isaconst{sgst{\isacharunderscore}{\kern0pt}ante}\ \isaconst{sri{\isacharunderscore}{\kern0pt}noX}\ \isavar{b}\ \isavar{P}\ \isavar{{\isasymGamma}}\ \isavar{c}\ {\isasymor}\ \isaconst{sri{\isacharunderscore}{\kern0pt}tab{\isachardot}{\kern0pt}sgsi{\isacharunderscore}{\kern0pt}ind}\ {\isacharbraceleft}{\kern0pt}{\isadigit{1}}{\isadigit{0}}{\isacharbraceright}{\kern0pt}\ \isavar{P}\ \isavar{{\isasymGamma}}\ \isavar{c}{\isacharparenright}{\kern0pt}}%
}%
\SNIP{SIGA-Paper-Statements:context:sri-host+7-0}{%
\isakeywordONE{context}\isamarkupfalse%
\ sri{\isacharunderscore}{\kern0pt}host%
}%
\SNIP{SIGA-Paper-Statements:thm:sgsi-A1-at1-0}{%
\isakeywordONE{thm}\isamarkupfalse%
\ sgsi{\isacharunderscore}{\kern0pt}A{\isadigit{1}}{\isacharunderscore}{\kern0pt}at{\isadigit{1}}%
\isanewline%
}%
\SNIP{SIGA-Paper-Statements:thm:sgsi-A1-at1-1}{%
\isa{{\isasymlbrakk}\isaconst{wfcW}\ {\isacharparenleft}{\kern0pt}\isaconst{wftx}\ \isafree{E}{\isacharparenright}{\kern0pt}\ \isavar{{\isasymDelta}}{\isacharsemicolon}{\kern0pt}\ \isavar{{\isasymDelta}}\ {\isasymturnstile}\ \isavar{x}\ \isactrlbold N{\isacharsemicolon}{\kern0pt}\ \isavar{{\isasymDelta}}\ {\isasymturnstile}\ \isavar{x}\ \isactrlbold {\isacharequal}{\kern0pt}\ \isactrlbold n{\isadigit{1}}{\isasymrbrakk}\ {\isasymLongrightarrow}\ \isavar{{\isasymDelta}}\ {\isasymturnstile}\ \isaconst{sgsi{\isacharunderscore}{\kern0pt}anteS}\ \isaconst{sgsi{\isacharunderscore}{\kern0pt}S}\ \isavar{x}}%
}%
\SNIP{SIGA-Paper-Statements:thm:sgsi-closure-0}{%
\isakeywordONE{thm}\isamarkupfalse%
\ sgsi{\isacharunderscore}{\kern0pt}closure%
\isanewline%
}%
\SNIP{SIGA-Paper-Statements:thm:sgsi-closure-1}{%
\isa{\isaconst{trmVar}\ \isavar{i}\ \isactrlbold N\ {\isasymtriangleright}\ \isactrlbold {\isasymnot}\isaconst{sgsi{\isacharunderscore}{\kern0pt}anteS}\ \isaconst{sgsi{\isacharunderscore}{\kern0pt}S}\ {\isacharparenleft}{\kern0pt}\isaconst{trmVar}\ \isavar{i}{\isacharparenright}{\kern0pt}\ {\isasymtriangleright}\ {\isasymemptyset}\ {\isasymturnstile}\ \isaconst{bsub}\ {\isacharparenleft}{\kern0pt}\isaconst{trmVar}\ \isavar{i}{\isacharparenright}{\kern0pt}\ \isaconst{sgsi{\isacharunderscore}{\kern0pt}S}}%
}%
\SNIP{SIGA-Paper-Statements:thm:sgsi-A0-at0-0}{%
\isakeywordONE{thm}\isamarkupfalse%
\ sgsi{\isacharunderscore}{\kern0pt}A{\isadigit{0}}{\isacharunderscore}{\kern0pt}at{\isadigit{0}}%
\isanewline%
}%
\SNIP{SIGA-Paper-Statements:thm:sgsi-A0-at0-1}{%
\isa{{\isasymlbrakk}\isaconst{wfcW}\ {\isacharparenleft}{\kern0pt}\isaconst{wftx}\ \isafree{E}{\isacharparenright}{\kern0pt}\ \isavar{{\isasymDelta}}{\isacharsemicolon}{\kern0pt}\ \isavar{{\isasymDelta}}\ {\isasymturnstile}\ \isavar{x}\ \isactrlbold N{\isacharsemicolon}{\kern0pt}\ \isavar{{\isasymDelta}}\ {\isasymturnstile}\ \isavar{x}\ \isactrlbold {\isacharequal}{\kern0pt}\ \isactrlbold {\isadigit{0}}{\isasymrbrakk}\ {\isasymLongrightarrow}\ \isavar{{\isasymDelta}}\ {\isasymturnstile}\ \isaconst{sgsi{\isacharunderscore}{\kern0pt}anteS}\ \isaconst{sgsi{\isacharunderscore}{\kern0pt}S{\isadigit{0}}}\ \isavar{x}}%
}%
\SNIP{SIGA-Paper-Statements:thm:sgsi-closure0-0}{%
\isakeywordONE{thm}\isamarkupfalse%
\ sgsi{\isacharunderscore}{\kern0pt}closure{\isadigit{0}}%
\isanewline%
}%
\SNIP{SIGA-Paper-Statements:thm:sgsi-closure0-1}{%
\isa{\isaconst{trmVar}\ \isavar{i}\ \isactrlbold N\ {\isasymtriangleright}\ \isactrlbold {\isasymnot}\isaconst{sgsi{\isacharunderscore}{\kern0pt}anteS}\ \isaconst{sgsi{\isacharunderscore}{\kern0pt}S{\isadigit{0}}}\ {\isacharparenleft}{\kern0pt}\isaconst{trmVar}\ \isavar{i}{\isacharparenright}{\kern0pt}\ {\isasymtriangleright}\ {\isasymemptyset}\ {\isasymturnstile}\ \isaconst{bsub}\ {\isacharparenleft}{\kern0pt}\isaconst{trmVar}\ \isavar{i}{\isacharparenright}{\kern0pt}\ \isaconst{sgsi{\isacharunderscore}{\kern0pt}S{\isadigit{0}}}}%
}%
\SNIP{SIGA-Paper-Statements:context:rga+42-0}{%
\isakeywordONE{context}\isamarkupfalse%
\ rga%
}%
\SNIP{SIGA-Paper-Statements:thm:sgsi-from-F1-0}{%
\isakeywordONE{thm}\isamarkupfalse%
\ sgsi{\isacharunderscore}{\kern0pt}from{\isacharunderscore}{\kern0pt}F{\isadigit{1}}%
\isanewline%
}%
\SNIP{SIGA-Paper-Statements:thm:sgsi-from-F1-1}{%
\isa{\isaconst{prf{\isacharunderscore}{\kern0pt}derives{\isachardot}{\kern0pt}entails}\ {\isacharparenleft}{\kern0pt}\isaconst{sri{\isacharunderscore}{\kern0pt}host{\isachardot}{\kern0pt}sri{\isacharunderscore}{\kern0pt}derives}\ {\isacharbraceleft}{\kern0pt}{\isadigit{1}}{\isadigit{0}}{\isacharbraceright}{\kern0pt}\ {\isacharparenleft}{\kern0pt}{\isasymlambda}{\isacharunderscore}{\kern0pt}{\isachardot}{\kern0pt}\ {\isadigit{1}}{\isacharparenright}{\kern0pt}\ \isaconst{sgst{\isacharunderscore}{\kern0pt}ante}\ \isaconst{sgsi{\isacharunderscore}{\kern0pt}Xg}\ {\isacharparenleft}{\kern0pt}{\isasymlambda}{\isacharunderscore}{\kern0pt}\ {\isacharunderscore}{\kern0pt}{\isachardot}{\kern0pt}\ {\isacharbrackleft}{\kern0pt}{\isacharbrackright}{\kern0pt}{\isacharparenright}{\kern0pt}{\isacharparenright}{\kern0pt}\ {\isacharbraceleft}{\kern0pt}{\isacharbar}{\kern0pt}\isaconst{sri{\isacharunderscore}{\kern0pt}tab{\isachardot}{\kern0pt}sri{\isacharunderscore}{\kern0pt}F}\ {\isadigit{1}}{\isadigit{0}}\ {\isacharbrackleft}{\kern0pt}\isactrlbold n{\isadigit{1}}{\isacharbrackright}{\kern0pt}\ {\isacharparenleft}{\kern0pt}\isactrlbold {\isadigit{0}}\ \isactrlbold {\isacharequal}{\kern0pt}\ \isactrlbold n{\isadigit{1}}{\isacharparenright}{\kern0pt}{\isacharbar}{\kern0pt}{\isacharbraceright}{\kern0pt}\ {\isacharparenleft}{\kern0pt}\isactrlbold {\isadigit{0}}\ \isactrlbold {\isacharequal}{\kern0pt}\ \isactrlbold n{\isadigit{1}}{\isacharparenright}{\kern0pt}}%
}%
\SNIP{SIGA-Paper-Statements:thm:sgsi-from-F1-noX-0}{%
\isakeywordONE{thm}\isamarkupfalse%
\ sgsi{\isacharunderscore}{\kern0pt}from{\isacharunderscore}{\kern0pt}F{\isadigit{1}}{\isacharunderscore}{\kern0pt}noX%
\isanewline%
}%
\SNIP{SIGA-Paper-Statements:thm:sgsi-from-F1-noX-1}{%
\isa{\isaconst{prf{\isacharunderscore}{\kern0pt}derives{\isachardot}{\kern0pt}entails}\ {\isacharparenleft}{\kern0pt}\isaconst{sri{\isacharunderscore}{\kern0pt}host{\isachardot}{\kern0pt}sri{\isacharunderscore}{\kern0pt}derives}\ {\isacharbraceleft}{\kern0pt}{\isadigit{1}}{\isadigit{0}}{\isacharbraceright}{\kern0pt}\ {\isacharparenleft}{\kern0pt}{\isasymlambda}{\isacharunderscore}{\kern0pt}{\isachardot}{\kern0pt}\ {\isadigit{1}}{\isacharparenright}{\kern0pt}\ \isaconst{sgst{\isacharunderscore}{\kern0pt}ante}\ \isaconst{sgsi{\isacharunderscore}{\kern0pt}Xn}\ {\isacharparenleft}{\kern0pt}{\isasymlambda}{\isacharunderscore}{\kern0pt}\ {\isacharunderscore}{\kern0pt}{\isachardot}{\kern0pt}\ {\isacharbrackleft}{\kern0pt}{\isacharbrackright}{\kern0pt}{\isacharparenright}{\kern0pt}{\isacharparenright}{\kern0pt}\ {\isacharbraceleft}{\kern0pt}{\isacharbar}{\kern0pt}\isaconst{sri{\isacharunderscore}{\kern0pt}tab{\isachardot}{\kern0pt}sri{\isacharunderscore}{\kern0pt}F}\ {\isadigit{1}}{\isadigit{0}}\ {\isacharbrackleft}{\kern0pt}\isactrlbold n{\isadigit{1}}{\isacharbrackright}{\kern0pt}\ {\isacharparenleft}{\kern0pt}\isactrlbold {\isadigit{0}}\ \isactrlbold {\isacharequal}{\kern0pt}\ \isactrlbold n{\isadigit{1}}{\isacharparenright}{\kern0pt}{\isacharbar}{\kern0pt}{\isacharbraceright}{\kern0pt}\ {\isacharparenleft}{\kern0pt}\isactrlbold {\isadigit{0}}\ \isactrlbold {\isacharequal}{\kern0pt}\ \isactrlbold n{\isadigit{1}}{\isacharparenright}{\kern0pt}}%
}%
\SNIP{SIGA-Paper-Statements:thm:sgsi-ext-bot-0}{%
\isakeywordONE{thm}\isamarkupfalse%
\ sgsi{\isacharunderscore}{\kern0pt}ext{\isacharunderscore}{\kern0pt}bot%
\isanewline%
}%
\SNIP{SIGA-Paper-Statements:thm:sgsi-ext-bot-1}{%
\isa{\isaconst{prf{\isacharunderscore}{\kern0pt}derives{\isachardot}{\kern0pt}entails}\ {\isacharparenleft}{\kern0pt}\isaconst{sri{\isacharunderscore}{\kern0pt}host{\isachardot}{\kern0pt}sri{\isacharunderscore}{\kern0pt}derives}\ {\isacharbraceleft}{\kern0pt}{\isadigit{1}}{\isadigit{0}}{\isacharbraceright}{\kern0pt}\ {\isacharparenleft}{\kern0pt}{\isasymlambda}{\isacharunderscore}{\kern0pt}{\isachardot}{\kern0pt}\ {\isadigit{1}}{\isacharparenright}{\kern0pt}\ \isaconst{sgst{\isacharunderscore}{\kern0pt}ante}\ \isaconst{sgsi{\isacharunderscore}{\kern0pt}Xg}\ {\isacharparenleft}{\kern0pt}{\isasymlambda}{\isacharunderscore}{\kern0pt}\ {\isacharunderscore}{\kern0pt}{\isachardot}{\kern0pt}\ {\isacharbrackleft}{\kern0pt}{\isacharbrackright}{\kern0pt}{\isacharparenright}{\kern0pt}{\isacharparenright}{\kern0pt}\ {\isasymemptyset}\ {\isacharparenleft}{\kern0pt}\isactrlbold {\isadigit{0}}\ \isactrlbold {\isacharequal}{\kern0pt}\ \isactrlbold n{\isadigit{1}}{\isacharparenright}{\kern0pt}}%
}%
\SNIP{SIGA-Paper-Statements:thm:sgsi-ext-bot-noX-0}{%
\isakeywordONE{thm}\isamarkupfalse%
\ sgsi{\isacharunderscore}{\kern0pt}ext{\isacharunderscore}{\kern0pt}bot{\isacharunderscore}{\kern0pt}noX%
\isanewline%
}%
\SNIP{SIGA-Paper-Statements:thm:sgsi-ext-bot-noX-1}{%
\isa{\isaconst{prf{\isacharunderscore}{\kern0pt}derives{\isachardot}{\kern0pt}entails}\ {\isacharparenleft}{\kern0pt}\isaconst{sri{\isacharunderscore}{\kern0pt}host{\isachardot}{\kern0pt}sri{\isacharunderscore}{\kern0pt}derives}\ {\isacharbraceleft}{\kern0pt}{\isadigit{1}}{\isadigit{0}}{\isacharbraceright}{\kern0pt}\ {\isacharparenleft}{\kern0pt}{\isasymlambda}{\isacharunderscore}{\kern0pt}{\isachardot}{\kern0pt}\ {\isadigit{1}}{\isacharparenright}{\kern0pt}\ \isaconst{sgst{\isacharunderscore}{\kern0pt}ante}\ \isaconst{sgsi{\isacharunderscore}{\kern0pt}Xn}\ {\isacharparenleft}{\kern0pt}{\isasymlambda}{\isacharunderscore}{\kern0pt}\ {\isacharunderscore}{\kern0pt}{\isachardot}{\kern0pt}\ {\isacharbrackleft}{\kern0pt}{\isacharbrackright}{\kern0pt}{\isacharparenright}{\kern0pt}{\isacharparenright}{\kern0pt}\ {\isasymemptyset}\ {\isacharparenleft}{\kern0pt}\isactrlbold {\isadigit{0}}\ \isactrlbold {\isacharequal}{\kern0pt}\ \isactrlbold n{\isadigit{1}}{\isacharparenright}{\kern0pt}}%
}%
\SNIP{SIGA-Paper-Statements:thm:sgsi-ext-bot-noE-0}{%
\isakeywordONE{thm}\isamarkupfalse%
\ sgsi{\isacharunderscore}{\kern0pt}ext{\isacharunderscore}{\kern0pt}bot{\isacharunderscore}{\kern0pt}noE%
\isanewline%
}%
\SNIP{SIGA-Paper-Statements:thm:sgsi-ext-bot-noE-1}{%
\isa{\isaconst{prf{\isacharunderscore}{\kern0pt}derives{\isachardot}{\kern0pt}entails}\ {\isacharparenleft}{\kern0pt}\isaconst{sri{\isacharunderscore}{\kern0pt}host{\isachardot}{\kern0pt}sri{\isacharunderscore}{\kern0pt}derives}\ {\isacharbraceleft}{\kern0pt}{\isadigit{1}}{\isadigit{0}}{\isacharbraceright}{\kern0pt}\ {\isacharparenleft}{\kern0pt}{\isasymlambda}{\isacharunderscore}{\kern0pt}{\isachardot}{\kern0pt}\ {\isadigit{1}}{\isacharparenright}{\kern0pt}\ \isaconst{sgst{\isacharunderscore}{\kern0pt}ante}\ \isaconst{sgsi{\isacharunderscore}{\kern0pt}Xg}\ {\isacharparenleft}{\kern0pt}{\isasymlambda}{\isacharunderscore}{\kern0pt}\ {\isacharunderscore}{\kern0pt}{\isachardot}{\kern0pt}\ {\isacharbrackleft}{\kern0pt}{\isacharbrackright}{\kern0pt}{\isacharparenright}{\kern0pt}{\isacharparenright}{\kern0pt}\ {\isasymemptyset}\ {\isacharparenleft}{\kern0pt}\isactrlbold {\isadigit{0}}\ \isactrlbold {\isacharequal}{\kern0pt}\ \isactrlbold n{\isadigit{1}}{\isacharparenright}{\kern0pt}}%
}%
\SNIP{SIGA-Paper-Statements:thm:sgsi-ext-bot-noE-noX-0}{%
\isakeywordONE{thm}\isamarkupfalse%
\ sgsi{\isacharunderscore}{\kern0pt}ext{\isacharunderscore}{\kern0pt}bot{\isacharunderscore}{\kern0pt}noE{\isacharunderscore}{\kern0pt}noX%
\isanewline%
}%
\SNIP{SIGA-Paper-Statements:thm:sgsi-ext-bot-noE-noX-1}{%
\isa{\isaconst{prf{\isacharunderscore}{\kern0pt}derives{\isachardot}{\kern0pt}entails}\ {\isacharparenleft}{\kern0pt}\isaconst{sri{\isacharunderscore}{\kern0pt}host{\isachardot}{\kern0pt}sri{\isacharunderscore}{\kern0pt}derives}\ {\isacharbraceleft}{\kern0pt}{\isadigit{1}}{\isadigit{0}}{\isacharbraceright}{\kern0pt}\ {\isacharparenleft}{\kern0pt}{\isasymlambda}{\isacharunderscore}{\kern0pt}{\isachardot}{\kern0pt}\ {\isadigit{1}}{\isacharparenright}{\kern0pt}\ \isaconst{sgst{\isacharunderscore}{\kern0pt}ante}\ \isaconst{sgsi{\isacharunderscore}{\kern0pt}Xn}\ {\isacharparenleft}{\kern0pt}{\isasymlambda}{\isacharunderscore}{\kern0pt}\ {\isacharunderscore}{\kern0pt}{\isachardot}{\kern0pt}\ {\isacharbrackleft}{\kern0pt}{\isacharbrackright}{\kern0pt}{\isacharparenright}{\kern0pt}{\isacharparenright}{\kern0pt}\ {\isasymemptyset}\ {\isacharparenleft}{\kern0pt}\isactrlbold {\isadigit{0}}\ \isactrlbold {\isacharequal}{\kern0pt}\ \isactrlbold n{\isadigit{1}}{\isacharparenright}{\kern0pt}}%
}%
\SNIP{SIGA-Paper-Statements:thm:sgsi-not-admissible-gfix-0}{%
\isakeywordONE{thm}\isamarkupfalse%
\ sgsi{\isacharunderscore}{\kern0pt}not{\isacharunderscore}{\kern0pt}admissible{\isacharunderscore}{\kern0pt}gfix%
\isanewline%
}%
\SNIP{SIGA-Paper-Statements:thm:sgsi-not-admissible-gfix-1}{%
\isa{\isaconst{prf{\isacharunderscore}{\kern0pt}derives{\isachardot}{\kern0pt}entails}\ {\isacharparenleft}{\kern0pt}\isaconst{sri{\isacharunderscore}{\kern0pt}host{\isachardot}{\kern0pt}sri{\isacharunderscore}{\kern0pt}derives}\ {\isacharbraceleft}{\kern0pt}{\isadigit{1}}{\isadigit{0}}{\isacharbraceright}{\kern0pt}\ {\isacharparenleft}{\kern0pt}{\isasymlambda}{\isacharunderscore}{\kern0pt}{\isachardot}{\kern0pt}\ {\isadigit{1}}{\isacharparenright}{\kern0pt}\ \isaconst{sgst{\isacharunderscore}{\kern0pt}ante}\ {\isacharparenleft}{\kern0pt}\isaconst{sri{\isacharunderscore}{\kern0pt}tab{\isachardot}{\kern0pt}sgf{\isacharunderscore}{\kern0pt}gfix}\ {\isacharbraceleft}{\kern0pt}{\isadigit{1}}{\isadigit{0}}{\isacharbraceright}{\kern0pt}\ {\isacharparenleft}{\kern0pt}{\isasymlambda}{\isacharunderscore}{\kern0pt}{\isachardot}{\kern0pt}\ {\isadigit{1}}{\isacharparenright}{\kern0pt}{\isacharparenright}{\kern0pt}\ {\isacharparenleft}{\kern0pt}{\isasymlambda}{\isacharunderscore}{\kern0pt}\ {\isacharunderscore}{\kern0pt}{\isachardot}{\kern0pt}\ {\isacharbrackleft}{\kern0pt}{\isacharbrackright}{\kern0pt}{\isacharparenright}{\kern0pt}{\isacharparenright}{\kern0pt}\ {\isasymemptyset}\ {\isacharparenleft}{\kern0pt}\isaconst{sri{\isacharunderscore}{\kern0pt}tab{\isachardot}{\kern0pt}sri{\isacharunderscore}{\kern0pt}F}\ {\isadigit{1}}{\isadigit{0}}\ {\isacharbrackleft}{\kern0pt}\isactrlbold n{\isadigit{1}}{\isacharbrackright}{\kern0pt}\ {\isacharparenleft}{\kern0pt}\isactrlbold {\isadigit{0}}\ \isactrlbold {\isacharequal}{\kern0pt}\ \isactrlbold n{\isadigit{1}}{\isacharparenright}{\kern0pt}{\isacharparenright}{\kern0pt}\ {\isasymand}\ \isaconst{prf{\isacharunderscore}{\kern0pt}derives{\isachardot}{\kern0pt}entails}\ {\isacharparenleft}{\kern0pt}\isaconst{sri{\isacharunderscore}{\kern0pt}host{\isachardot}{\kern0pt}sri{\isacharunderscore}{\kern0pt}derives}\ {\isacharbraceleft}{\kern0pt}{\isadigit{1}}{\isadigit{0}}{\isacharbraceright}{\kern0pt}\ {\isacharparenleft}{\kern0pt}{\isasymlambda}{\isacharunderscore}{\kern0pt}{\isachardot}{\kern0pt}\ {\isadigit{1}}{\isacharparenright}{\kern0pt}\ \isaconst{sgst{\isacharunderscore}{\kern0pt}ante}\ {\isacharparenleft}{\kern0pt}\isaconst{sri{\isacharunderscore}{\kern0pt}tab{\isachardot}{\kern0pt}sgf{\isacharunderscore}{\kern0pt}gfix}\ {\isacharbraceleft}{\kern0pt}{\isadigit{1}}{\isadigit{0}}{\isacharbraceright}{\kern0pt}\ {\isacharparenleft}{\kern0pt}{\isasymlambda}{\isacharunderscore}{\kern0pt}{\isachardot}{\kern0pt}\ {\isadigit{1}}{\isacharparenright}{\kern0pt}{\isacharparenright}{\kern0pt}\ {\isacharparenleft}{\kern0pt}{\isasymlambda}{\isacharunderscore}{\kern0pt}\ {\isacharunderscore}{\kern0pt}{\isachardot}{\kern0pt}\ {\isacharbrackleft}{\kern0pt}{\isacharbrackright}{\kern0pt}{\isacharparenright}{\kern0pt}{\isacharparenright}{\kern0pt}\ {\isasymemptyset}\ {\isacharparenleft}{\kern0pt}\isactrlbold n{\isadigit{1}}\ \isactrlbold N{\isacharparenright}{\kern0pt}\ {\isasymand}\ \isaconst{prf{\isacharunderscore}{\kern0pt}derives{\isachardot}{\kern0pt}entails}\ {\isacharparenleft}{\kern0pt}\isaconst{sri{\isacharunderscore}{\kern0pt}host{\isachardot}{\kern0pt}sri{\isacharunderscore}{\kern0pt}derives}\ {\isacharbraceleft}{\kern0pt}{\isadigit{1}}{\isadigit{0}}{\isacharbraceright}{\kern0pt}\ {\isacharparenleft}{\kern0pt}{\isasymlambda}{\isacharunderscore}{\kern0pt}{\isachardot}{\kern0pt}\ {\isadigit{1}}{\isacharparenright}{\kern0pt}\ \isaconst{sgst{\isacharunderscore}{\kern0pt}ante}\ {\isacharparenleft}{\kern0pt}\isaconst{sri{\isacharunderscore}{\kern0pt}tab{\isachardot}{\kern0pt}sgf{\isacharunderscore}{\kern0pt}gfix}\ {\isacharbraceleft}{\kern0pt}{\isadigit{1}}{\isadigit{0}}{\isacharbraceright}{\kern0pt}\ {\isacharparenleft}{\kern0pt}{\isasymlambda}{\isacharunderscore}{\kern0pt}{\isachardot}{\kern0pt}\ {\isadigit{1}}{\isacharparenright}{\kern0pt}{\isacharparenright}{\kern0pt}\ {\isacharparenleft}{\kern0pt}{\isasymlambda}{\isacharunderscore}{\kern0pt}\ {\isacharunderscore}{\kern0pt}{\isachardot}{\kern0pt}\ {\isacharbrackleft}{\kern0pt}{\isacharbrackright}{\kern0pt}{\isacharparenright}{\kern0pt}{\isacharparenright}{\kern0pt}\ {\isacharparenleft}{\kern0pt}\isactrlbold v\isactrlsub {\isadigit{0}}\ \isactrlbold N\ {\isasymtriangleright}\ \isactrlbold {\isasymnot}\isaconst{sgsi{\isacharunderscore}{\kern0pt}anteS}\ \isaconst{sgsi{\isacharunderscore}{\kern0pt}S}\ \isactrlbold v\isactrlsub {\isadigit{0}}\ {\isasymtriangleright}\ {\isasymemptyset}{\isacharparenright}{\kern0pt}\ {\isacharparenleft}{\kern0pt}\isaconst{bsub}\ \isactrlbold v\isactrlsub {\isadigit{0}}\ \isaconst{sgsi{\isacharunderscore}{\kern0pt}S}{\isacharparenright}{\kern0pt}\ {\isasymand}\ \isaconst{prf{\isacharunderscore}{\kern0pt}derives{\isachardot}{\kern0pt}entails}\ {\isacharparenleft}{\kern0pt}\isaconst{sri{\isacharunderscore}{\kern0pt}host{\isachardot}{\kern0pt}sri{\isacharunderscore}{\kern0pt}derives}\ {\isacharbraceleft}{\kern0pt}{\isadigit{1}}{\isadigit{0}}{\isacharbraceright}{\kern0pt}\ {\isacharparenleft}{\kern0pt}{\isasymlambda}{\isacharunderscore}{\kern0pt}{\isachardot}{\kern0pt}\ {\isadigit{1}}{\isacharparenright}{\kern0pt}\ \isaconst{sgst{\isacharunderscore}{\kern0pt}ante}\ {\isacharparenleft}{\kern0pt}\isaconst{sri{\isacharunderscore}{\kern0pt}tab{\isachardot}{\kern0pt}sgf{\isacharunderscore}{\kern0pt}gfix}\ {\isacharbraceleft}{\kern0pt}{\isadigit{1}}{\isadigit{0}}{\isacharbraceright}{\kern0pt}\ {\isacharparenleft}{\kern0pt}{\isasymlambda}{\isacharunderscore}{\kern0pt}{\isachardot}{\kern0pt}\ {\isadigit{1}}{\isacharparenright}{\kern0pt}{\isacharparenright}{\kern0pt}\ {\isacharparenleft}{\kern0pt}{\isasymlambda}{\isacharunderscore}{\kern0pt}\ {\isacharunderscore}{\kern0pt}{\isachardot}{\kern0pt}\ {\isacharbrackleft}{\kern0pt}{\isacharbrackright}{\kern0pt}{\isacharparenright}{\kern0pt}{\isacharparenright}{\kern0pt}\ {\isasymemptyset}\ {\isacharparenleft}{\kern0pt}\isactrlbold {\isasymnot}\isaconst{bsub}\ {\isacharparenleft}{\kern0pt}\isactrlbold n{\isadigit{1}}{\isacharparenright}{\kern0pt}\ \isaconst{sgsi{\isacharunderscore}{\kern0pt}S}{\isacharparenright}{\kern0pt}\ {\isasymand}\ {\isasymnot}\ \isaconst{prf{\isacharunderscore}{\kern0pt}derives{\isachardot}{\kern0pt}entails}\ {\isacharparenleft}{\kern0pt}\isaconst{sri{\isacharunderscore}{\kern0pt}host{\isachardot}{\kern0pt}sri{\isacharunderscore}{\kern0pt}derives}\ {\isacharbraceleft}{\kern0pt}{\isadigit{1}}{\isadigit{0}}{\isacharbraceright}{\kern0pt}\ {\isacharparenleft}{\kern0pt}{\isasymlambda}{\isacharunderscore}{\kern0pt}{\isachardot}{\kern0pt}\ {\isadigit{1}}{\isacharparenright}{\kern0pt}\ \isaconst{sgst{\isacharunderscore}{\kern0pt}ante}\ {\isacharparenleft}{\kern0pt}\isaconst{sri{\isacharunderscore}{\kern0pt}tab{\isachardot}{\kern0pt}sgf{\isacharunderscore}{\kern0pt}gfix}\ {\isacharbraceleft}{\kern0pt}{\isadigit{1}}{\isadigit{0}}{\isacharbraceright}{\kern0pt}\ {\isacharparenleft}{\kern0pt}{\isasymlambda}{\isacharunderscore}{\kern0pt}{\isachardot}{\kern0pt}\ {\isadigit{1}}{\isacharparenright}{\kern0pt}{\isacharparenright}{\kern0pt}\ {\isacharparenleft}{\kern0pt}{\isasymlambda}{\isacharunderscore}{\kern0pt}\ {\isacharunderscore}{\kern0pt}{\isachardot}{\kern0pt}\ {\isacharbrackleft}{\kern0pt}{\isacharbrackright}{\kern0pt}{\isacharparenright}{\kern0pt}{\isacharparenright}{\kern0pt}\ {\isasymemptyset}\ {\isacharparenleft}{\kern0pt}\isaconst{bsub}\ {\isacharparenleft}{\kern0pt}\isactrlbold n{\isadigit{1}}{\isacharparenright}{\kern0pt}\ \isaconst{sgsi{\isacharunderscore}{\kern0pt}S}{\isacharparenright}{\kern0pt}}%
}%
\SNIP{SIGA-Paper-Statements:thm:sgsi-not-admissible-noX-0}{%
\isakeywordONE{thm}\isamarkupfalse%
\ sgsi{\isacharunderscore}{\kern0pt}not{\isacharunderscore}{\kern0pt}admissible{\isacharunderscore}{\kern0pt}noX%
\isanewline%
}%
\SNIP{SIGA-Paper-Statements:thm:sgsi-not-admissible-noX-1}{%
\isa{\isaconst{prf{\isacharunderscore}{\kern0pt}derives{\isachardot}{\kern0pt}entails}\ {\isacharparenleft}{\kern0pt}\isaconst{sri{\isacharunderscore}{\kern0pt}host{\isachardot}{\kern0pt}sri{\isacharunderscore}{\kern0pt}derives}\ {\isacharbraceleft}{\kern0pt}{\isadigit{1}}{\isadigit{0}}{\isacharbraceright}{\kern0pt}\ {\isacharparenleft}{\kern0pt}{\isasymlambda}{\isacharunderscore}{\kern0pt}{\isachardot}{\kern0pt}\ {\isadigit{1}}{\isacharparenright}{\kern0pt}\ \isaconst{sgst{\isacharunderscore}{\kern0pt}ante}\ \isaconst{sri{\isacharunderscore}{\kern0pt}noX}\ {\isacharparenleft}{\kern0pt}{\isasymlambda}{\isacharunderscore}{\kern0pt}\ {\isacharunderscore}{\kern0pt}{\isachardot}{\kern0pt}\ {\isacharbrackleft}{\kern0pt}{\isacharbrackright}{\kern0pt}{\isacharparenright}{\kern0pt}{\isacharparenright}{\kern0pt}\ {\isasymemptyset}\ {\isacharparenleft}{\kern0pt}\isaconst{sri{\isacharunderscore}{\kern0pt}tab{\isachardot}{\kern0pt}sri{\isacharunderscore}{\kern0pt}F}\ {\isadigit{1}}{\isadigit{0}}\ {\isacharbrackleft}{\kern0pt}\isactrlbold n{\isadigit{1}}{\isacharbrackright}{\kern0pt}\ {\isacharparenleft}{\kern0pt}\isactrlbold {\isadigit{0}}\ \isactrlbold {\isacharequal}{\kern0pt}\ \isactrlbold n{\isadigit{1}}{\isacharparenright}{\kern0pt}{\isacharparenright}{\kern0pt}\ {\isasymand}\ \isaconst{prf{\isacharunderscore}{\kern0pt}derives{\isachardot}{\kern0pt}entails}\ {\isacharparenleft}{\kern0pt}\isaconst{sri{\isacharunderscore}{\kern0pt}host{\isachardot}{\kern0pt}sri{\isacharunderscore}{\kern0pt}derives}\ {\isacharbraceleft}{\kern0pt}{\isadigit{1}}{\isadigit{0}}{\isacharbraceright}{\kern0pt}\ {\isacharparenleft}{\kern0pt}{\isasymlambda}{\isacharunderscore}{\kern0pt}{\isachardot}{\kern0pt}\ {\isadigit{1}}{\isacharparenright}{\kern0pt}\ \isaconst{sgst{\isacharunderscore}{\kern0pt}ante}\ \isaconst{sri{\isacharunderscore}{\kern0pt}noX}\ {\isacharparenleft}{\kern0pt}{\isasymlambda}{\isacharunderscore}{\kern0pt}\ {\isacharunderscore}{\kern0pt}{\isachardot}{\kern0pt}\ {\isacharbrackleft}{\kern0pt}{\isacharbrackright}{\kern0pt}{\isacharparenright}{\kern0pt}{\isacharparenright}{\kern0pt}\ {\isasymemptyset}\ {\isacharparenleft}{\kern0pt}\isactrlbold n{\isadigit{1}}\ \isactrlbold N{\isacharparenright}{\kern0pt}\ {\isasymand}\ \isaconst{prf{\isacharunderscore}{\kern0pt}derives{\isachardot}{\kern0pt}entails}\ {\isacharparenleft}{\kern0pt}\isaconst{sri{\isacharunderscore}{\kern0pt}host{\isachardot}{\kern0pt}sri{\isacharunderscore}{\kern0pt}derives}\ {\isacharbraceleft}{\kern0pt}{\isadigit{1}}{\isadigit{0}}{\isacharbraceright}{\kern0pt}\ {\isacharparenleft}{\kern0pt}{\isasymlambda}{\isacharunderscore}{\kern0pt}{\isachardot}{\kern0pt}\ {\isadigit{1}}{\isacharparenright}{\kern0pt}\ \isaconst{sgst{\isacharunderscore}{\kern0pt}ante}\ \isaconst{sri{\isacharunderscore}{\kern0pt}noX}\ {\isacharparenleft}{\kern0pt}{\isasymlambda}{\isacharunderscore}{\kern0pt}\ {\isacharunderscore}{\kern0pt}{\isachardot}{\kern0pt}\ {\isacharbrackleft}{\kern0pt}{\isacharbrackright}{\kern0pt}{\isacharparenright}{\kern0pt}{\isacharparenright}{\kern0pt}\ {\isacharparenleft}{\kern0pt}\isactrlbold v\isactrlsub {\isadigit{0}}\ \isactrlbold N\ {\isasymtriangleright}\ \isactrlbold {\isasymnot}\isaconst{sgsi{\isacharunderscore}{\kern0pt}anteS}\ \isaconst{sgsi{\isacharunderscore}{\kern0pt}S}\ \isactrlbold v\isactrlsub {\isadigit{0}}\ {\isasymtriangleright}\ {\isasymemptyset}{\isacharparenright}{\kern0pt}\ {\isacharparenleft}{\kern0pt}\isaconst{bsub}\ \isactrlbold v\isactrlsub {\isadigit{0}}\ \isaconst{sgsi{\isacharunderscore}{\kern0pt}S}{\isacharparenright}{\kern0pt}\ {\isasymand}\ \isaconst{prf{\isacharunderscore}{\kern0pt}derives{\isachardot}{\kern0pt}entails}\ {\isacharparenleft}{\kern0pt}\isaconst{sri{\isacharunderscore}{\kern0pt}host{\isachardot}{\kern0pt}sri{\isacharunderscore}{\kern0pt}derives}\ {\isacharbraceleft}{\kern0pt}{\isadigit{1}}{\isadigit{0}}{\isacharbraceright}{\kern0pt}\ {\isacharparenleft}{\kern0pt}{\isasymlambda}{\isacharunderscore}{\kern0pt}{\isachardot}{\kern0pt}\ {\isadigit{1}}{\isacharparenright}{\kern0pt}\ \isaconst{sgst{\isacharunderscore}{\kern0pt}ante}\ \isaconst{sri{\isacharunderscore}{\kern0pt}noX}\ {\isacharparenleft}{\kern0pt}{\isasymlambda}{\isacharunderscore}{\kern0pt}\ {\isacharunderscore}{\kern0pt}{\isachardot}{\kern0pt}\ {\isacharbrackleft}{\kern0pt}{\isacharbrackright}{\kern0pt}{\isacharparenright}{\kern0pt}{\isacharparenright}{\kern0pt}\ {\isasymemptyset}\ {\isacharparenleft}{\kern0pt}\isactrlbold {\isasymnot}\isaconst{bsub}\ {\isacharparenleft}{\kern0pt}\isactrlbold n{\isadigit{1}}{\isacharparenright}{\kern0pt}\ \isaconst{sgsi{\isacharunderscore}{\kern0pt}S}{\isacharparenright}{\kern0pt}\ {\isasymand}\ {\isasymnot}\ \isaconst{prf{\isacharunderscore}{\kern0pt}derives{\isachardot}{\kern0pt}entails}\ {\isacharparenleft}{\kern0pt}\isaconst{sri{\isacharunderscore}{\kern0pt}host{\isachardot}{\kern0pt}sri{\isacharunderscore}{\kern0pt}derives}\ {\isacharbraceleft}{\kern0pt}{\isadigit{1}}{\isadigit{0}}{\isacharbraceright}{\kern0pt}\ {\isacharparenleft}{\kern0pt}{\isasymlambda}{\isacharunderscore}{\kern0pt}{\isachardot}{\kern0pt}\ {\isadigit{1}}{\isacharparenright}{\kern0pt}\ \isaconst{sgst{\isacharunderscore}{\kern0pt}ante}\ \isaconst{sri{\isacharunderscore}{\kern0pt}noX}\ {\isacharparenleft}{\kern0pt}{\isasymlambda}{\isacharunderscore}{\kern0pt}\ {\isacharunderscore}{\kern0pt}{\isachardot}{\kern0pt}\ {\isacharbrackleft}{\kern0pt}{\isacharbrackright}{\kern0pt}{\isacharparenright}{\kern0pt}{\isacharparenright}{\kern0pt}\ {\isasymemptyset}\ {\isacharparenleft}{\kern0pt}\isaconst{bsub}\ {\isacharparenleft}{\kern0pt}\isactrlbold n{\isadigit{1}}{\isacharparenright}{\kern0pt}\ \isaconst{sgsi{\isacharunderscore}{\kern0pt}S}{\isacharparenright}{\kern0pt}}%
}%
\SNIP{SIGA-Paper-Statements:thm:sgsi-ent-differ-0}{%
\isakeywordONE{thm}\isamarkupfalse%
\ sgsi{\isacharunderscore}{\kern0pt}ent{\isacharunderscore}{\kern0pt}differ%
\isanewline%
}%
\SNIP{SIGA-Paper-Statements:thm:sgsi-ent-differ-1}{%
\isa{\isaconst{prf{\isacharunderscore}{\kern0pt}derives{\isachardot}{\kern0pt}entails}\ {\isacharparenleft}{\kern0pt}\isaconst{sri{\isacharunderscore}{\kern0pt}host{\isachardot}{\kern0pt}sri{\isacharunderscore}{\kern0pt}derives}\ {\isacharbraceleft}{\kern0pt}{\isadigit{1}}{\isadigit{0}}{\isacharbraceright}{\kern0pt}\ {\isacharparenleft}{\kern0pt}{\isasymlambda}{\isacharunderscore}{\kern0pt}{\isachardot}{\kern0pt}\ {\isadigit{1}}{\isacharparenright}{\kern0pt}\ \isaconst{sgst{\isacharunderscore}{\kern0pt}ante}\ \isaconst{sgsi{\isacharunderscore}{\kern0pt}Xg}\ {\isacharparenleft}{\kern0pt}{\isasymlambda}{\isacharunderscore}{\kern0pt}\ {\isacharunderscore}{\kern0pt}{\isachardot}{\kern0pt}\ {\isacharbrackleft}{\kern0pt}{\isacharbrackright}{\kern0pt}{\isacharparenright}{\kern0pt}{\isacharparenright}{\kern0pt}\ {\isasymemptyset}\ {\isacharparenleft}{\kern0pt}\isactrlbold {\isadigit{0}}\ \isactrlbold {\isacharequal}{\kern0pt}\ \isactrlbold n{\isadigit{1}}{\isacharparenright}{\kern0pt}\ {\isasymand}\ {\isasymnot}\ \isaconst{prf{\isacharunderscore}{\kern0pt}derives{\isachardot}{\kern0pt}entails}\ {\isacharparenleft}{\kern0pt}\isaconst{sri{\isacharunderscore}{\kern0pt}host{\isachardot}{\kern0pt}sri{\isacharunderscore}{\kern0pt}derives}\ {\isacharbraceleft}{\kern0pt}{\isadigit{1}}{\isadigit{0}}{\isacharbraceright}{\kern0pt}\ {\isacharparenleft}{\kern0pt}{\isasymlambda}{\isacharunderscore}{\kern0pt}{\isachardot}{\kern0pt}\ {\isadigit{1}}{\isacharparenright}{\kern0pt}\ \isaconst{sgst{\isacharunderscore}{\kern0pt}ante}\ {\isacharparenleft}{\kern0pt}\isaconst{sri{\isacharunderscore}{\kern0pt}tab{\isachardot}{\kern0pt}sgf{\isacharunderscore}{\kern0pt}gfix}\ {\isacharbraceleft}{\kern0pt}{\isadigit{1}}{\isadigit{0}}{\isacharbraceright}{\kern0pt}\ {\isacharparenleft}{\kern0pt}{\isasymlambda}{\isacharunderscore}{\kern0pt}{\isachardot}{\kern0pt}\ {\isadigit{1}}{\isacharparenright}{\kern0pt}{\isacharparenright}{\kern0pt}\ {\isacharparenleft}{\kern0pt}{\isasymlambda}{\isacharunderscore}{\kern0pt}\ {\isacharunderscore}{\kern0pt}{\isachardot}{\kern0pt}\ {\isacharbrackleft}{\kern0pt}{\isacharbrackright}{\kern0pt}{\isacharparenright}{\kern0pt}{\isacharparenright}{\kern0pt}\ {\isasymemptyset}\ {\isacharparenleft}{\kern0pt}\isactrlbold {\isadigit{0}}\ \isactrlbold {\isacharequal}{\kern0pt}\ \isactrlbold n{\isadigit{1}}{\isacharparenright}{\kern0pt}\ {\isasymand}\ \isaconst{prf{\isacharunderscore}{\kern0pt}derives{\isachardot}{\kern0pt}entails}\ {\isacharparenleft}{\kern0pt}\isaconst{sri{\isacharunderscore}{\kern0pt}host{\isachardot}{\kern0pt}sri{\isacharunderscore}{\kern0pt}derives}\ {\isacharbraceleft}{\kern0pt}{\isadigit{1}}{\isadigit{0}}{\isacharbraceright}{\kern0pt}\ {\isacharparenleft}{\kern0pt}{\isasymlambda}{\isacharunderscore}{\kern0pt}{\isachardot}{\kern0pt}\ {\isadigit{1}}{\isacharparenright}{\kern0pt}\ \isaconst{sgst{\isacharunderscore}{\kern0pt}ante}\ \isaconst{sgsi{\isacharunderscore}{\kern0pt}Xg}\ {\isacharparenleft}{\kern0pt}{\isasymlambda}{\isacharunderscore}{\kern0pt}\ {\isacharunderscore}{\kern0pt}{\isachardot}{\kern0pt}\ {\isacharbrackleft}{\kern0pt}{\isacharbrackright}{\kern0pt}{\isacharparenright}{\kern0pt}{\isacharparenright}{\kern0pt}\ {\isasymnoteq}\ \isaconst{prf{\isacharunderscore}{\kern0pt}derives{\isachardot}{\kern0pt}entails}\ {\isacharparenleft}{\kern0pt}\isaconst{sri{\isacharunderscore}{\kern0pt}host{\isachardot}{\kern0pt}sri{\isacharunderscore}{\kern0pt}derives}\ {\isacharbraceleft}{\kern0pt}{\isadigit{1}}{\isadigit{0}}{\isacharbraceright}{\kern0pt}\ {\isacharparenleft}{\kern0pt}{\isasymlambda}{\isacharunderscore}{\kern0pt}{\isachardot}{\kern0pt}\ {\isadigit{1}}{\isacharparenright}{\kern0pt}\ \isaconst{sgst{\isacharunderscore}{\kern0pt}ante}\ {\isacharparenleft}{\kern0pt}\isaconst{sri{\isacharunderscore}{\kern0pt}tab{\isachardot}{\kern0pt}sgf{\isacharunderscore}{\kern0pt}gfix}\ {\isacharbraceleft}{\kern0pt}{\isadigit{1}}{\isadigit{0}}{\isacharbraceright}{\kern0pt}\ {\isacharparenleft}{\kern0pt}{\isasymlambda}{\isacharunderscore}{\kern0pt}{\isachardot}{\kern0pt}\ {\isadigit{1}}{\isacharparenright}{\kern0pt}{\isacharparenright}{\kern0pt}\ {\isacharparenleft}{\kern0pt}{\isasymlambda}{\isacharunderscore}{\kern0pt}\ {\isacharunderscore}{\kern0pt}{\isachardot}{\kern0pt}\ {\isacharbrackleft}{\kern0pt}{\isacharbrackright}{\kern0pt}{\isacharparenright}{\kern0pt}{\isacharparenright}{\kern0pt}}%
}%
\SNIP{SIGA-Paper-Statements:thm:sgsi-ent-differ-noX-0}{%
\isakeywordONE{thm}\isamarkupfalse%
\ sgsi{\isacharunderscore}{\kern0pt}ent{\isacharunderscore}{\kern0pt}differ{\isacharunderscore}{\kern0pt}noX%
\isanewline%
}%
\SNIP{SIGA-Paper-Statements:thm:sgsi-ent-differ-noX-1}{%
\isa{\isaconst{prf{\isacharunderscore}{\kern0pt}derives{\isachardot}{\kern0pt}entails}\ {\isacharparenleft}{\kern0pt}\isaconst{sri{\isacharunderscore}{\kern0pt}host{\isachardot}{\kern0pt}sri{\isacharunderscore}{\kern0pt}derives}\ {\isacharbraceleft}{\kern0pt}{\isadigit{1}}{\isadigit{0}}{\isacharbraceright}{\kern0pt}\ {\isacharparenleft}{\kern0pt}{\isasymlambda}{\isacharunderscore}{\kern0pt}{\isachardot}{\kern0pt}\ {\isadigit{1}}{\isacharparenright}{\kern0pt}\ \isaconst{sgst{\isacharunderscore}{\kern0pt}ante}\ \isaconst{sgsi{\isacharunderscore}{\kern0pt}Xn}\ {\isacharparenleft}{\kern0pt}{\isasymlambda}{\isacharunderscore}{\kern0pt}\ {\isacharunderscore}{\kern0pt}{\isachardot}{\kern0pt}\ {\isacharbrackleft}{\kern0pt}{\isacharbrackright}{\kern0pt}{\isacharparenright}{\kern0pt}{\isacharparenright}{\kern0pt}\ {\isasymemptyset}\ {\isacharparenleft}{\kern0pt}\isactrlbold {\isadigit{0}}\ \isactrlbold {\isacharequal}{\kern0pt}\ \isactrlbold n{\isadigit{1}}{\isacharparenright}{\kern0pt}\ {\isasymand}\ {\isasymnot}\ \isaconst{prf{\isacharunderscore}{\kern0pt}derives{\isachardot}{\kern0pt}entails}\ {\isacharparenleft}{\kern0pt}\isaconst{sri{\isacharunderscore}{\kern0pt}host{\isachardot}{\kern0pt}sri{\isacharunderscore}{\kern0pt}derives}\ {\isacharbraceleft}{\kern0pt}{\isadigit{1}}{\isadigit{0}}{\isacharbraceright}{\kern0pt}\ {\isacharparenleft}{\kern0pt}{\isasymlambda}{\isacharunderscore}{\kern0pt}{\isachardot}{\kern0pt}\ {\isadigit{1}}{\isacharparenright}{\kern0pt}\ \isaconst{sgst{\isacharunderscore}{\kern0pt}ante}\ \isaconst{sri{\isacharunderscore}{\kern0pt}noX}\ {\isacharparenleft}{\kern0pt}{\isasymlambda}{\isacharunderscore}{\kern0pt}\ {\isacharunderscore}{\kern0pt}{\isachardot}{\kern0pt}\ {\isacharbrackleft}{\kern0pt}{\isacharbrackright}{\kern0pt}{\isacharparenright}{\kern0pt}{\isacharparenright}{\kern0pt}\ {\isasymemptyset}\ {\isacharparenleft}{\kern0pt}\isactrlbold {\isadigit{0}}\ \isactrlbold {\isacharequal}{\kern0pt}\ \isactrlbold n{\isadigit{1}}{\isacharparenright}{\kern0pt}\ {\isasymand}\ \isaconst{prf{\isacharunderscore}{\kern0pt}derives{\isachardot}{\kern0pt}entails}\ {\isacharparenleft}{\kern0pt}\isaconst{sri{\isacharunderscore}{\kern0pt}host{\isachardot}{\kern0pt}sri{\isacharunderscore}{\kern0pt}derives}\ {\isacharbraceleft}{\kern0pt}{\isadigit{1}}{\isadigit{0}}{\isacharbraceright}{\kern0pt}\ {\isacharparenleft}{\kern0pt}{\isasymlambda}{\isacharunderscore}{\kern0pt}{\isachardot}{\kern0pt}\ {\isadigit{1}}{\isacharparenright}{\kern0pt}\ \isaconst{sgst{\isacharunderscore}{\kern0pt}ante}\ \isaconst{sgsi{\isacharunderscore}{\kern0pt}Xn}\ {\isacharparenleft}{\kern0pt}{\isasymlambda}{\isacharunderscore}{\kern0pt}\ {\isacharunderscore}{\kern0pt}{\isachardot}{\kern0pt}\ {\isacharbrackleft}{\kern0pt}{\isacharbrackright}{\kern0pt}{\isacharparenright}{\kern0pt}{\isacharparenright}{\kern0pt}\ {\isasymnoteq}\ \isaconst{prf{\isacharunderscore}{\kern0pt}derives{\isachardot}{\kern0pt}entails}\ {\isacharparenleft}{\kern0pt}\isaconst{sri{\isacharunderscore}{\kern0pt}host{\isachardot}{\kern0pt}sri{\isacharunderscore}{\kern0pt}derives}\ {\isacharbraceleft}{\kern0pt}{\isadigit{1}}{\isadigit{0}}{\isacharbraceright}{\kern0pt}\ {\isacharparenleft}{\kern0pt}{\isasymlambda}{\isacharunderscore}{\kern0pt}{\isachardot}{\kern0pt}\ {\isadigit{1}}{\isacharparenright}{\kern0pt}\ \isaconst{sgst{\isacharunderscore}{\kern0pt}ante}\ \isaconst{sri{\isacharunderscore}{\kern0pt}noX}\ {\isacharparenleft}{\kern0pt}{\isasymlambda}{\isacharunderscore}{\kern0pt}\ {\isacharunderscore}{\kern0pt}{\isachardot}{\kern0pt}\ {\isacharbrackleft}{\kern0pt}{\isacharbrackright}{\kern0pt}{\isacharparenright}{\kern0pt}{\isacharparenright}{\kern0pt}}%
}%
\SNIP{SIGA-Paper-Statements:thm:sgsi-F-iff-odd-0}{%
\isakeywordONE{thm}\isamarkupfalse%
\ sgsi{\isacharunderscore}{\kern0pt}F{\isacharunderscore}{\kern0pt}iff{\isacharunderscore}{\kern0pt}odd%
\isanewline%
}%
\SNIP{SIGA-Paper-Statements:thm:sgsi-F-iff-odd-1}{%
\isa{\isaconst{prf{\isacharunderscore}{\kern0pt}derives{\isachardot}{\kern0pt}entails}\ {\isacharparenleft}{\kern0pt}\isaconst{sri{\isacharunderscore}{\kern0pt}host{\isachardot}{\kern0pt}sri{\isacharunderscore}{\kern0pt}derives}\ {\isacharbraceleft}{\kern0pt}{\isadigit{1}}{\isadigit{0}}{\isacharbraceright}{\kern0pt}\ {\isacharparenleft}{\kern0pt}{\isasymlambda}{\isacharunderscore}{\kern0pt}{\isachardot}{\kern0pt}\ {\isadigit{1}}{\isacharparenright}{\kern0pt}\ \isaconst{sgst{\isacharunderscore}{\kern0pt}ante}\ {\isacharparenleft}{\kern0pt}\isaconst{sri{\isacharunderscore}{\kern0pt}tab{\isachardot}{\kern0pt}sgf{\isacharunderscore}{\kern0pt}gfix}\ {\isacharbraceleft}{\kern0pt}{\isadigit{1}}{\isadigit{0}}{\isacharbraceright}{\kern0pt}\ {\isacharparenleft}{\kern0pt}{\isasymlambda}{\isacharunderscore}{\kern0pt}{\isachardot}{\kern0pt}\ {\isadigit{1}}{\isacharparenright}{\kern0pt}{\isacharparenright}{\kern0pt}\ {\isacharparenleft}{\kern0pt}{\isasymlambda}{\isacharunderscore}{\kern0pt}\ {\isacharunderscore}{\kern0pt}{\isachardot}{\kern0pt}\ {\isacharbrackleft}{\kern0pt}{\isacharbrackright}{\kern0pt}{\isacharparenright}{\kern0pt}{\isacharparenright}{\kern0pt}\ {\isasymemptyset}\ {\isacharparenleft}{\kern0pt}\isaconst{sri{\isacharunderscore}{\kern0pt}tab{\isachardot}{\kern0pt}sri{\isacharunderscore}{\kern0pt}F}\ {\isadigit{1}}{\isadigit{0}}\ {\isacharbrackleft}{\kern0pt}\isactrlbold n\isavar{n}{\isacharbrackright}{\kern0pt}\ {\isacharparenleft}{\kern0pt}\isactrlbold {\isadigit{0}}\ \isactrlbold {\isacharequal}{\kern0pt}\ \isactrlbold n{\isadigit{1}}{\isacharparenright}{\kern0pt}{\isacharparenright}{\kern0pt}\ {\isacharequal}{\kern0pt}\ \isaconst{odd}\ \isavar{n}}%
}%
\SNIP{SIGA-Paper-Statements:thm:sgsi-bot-iff-even-0}{%
\isakeywordONE{thm}\isamarkupfalse%
\ sgsi{\isacharunderscore}{\kern0pt}bot{\isacharunderscore}{\kern0pt}iff{\isacharunderscore}{\kern0pt}even%
\isanewline%
}%
\SNIP{SIGA-Paper-Statements:thm:sgsi-bot-iff-even-1}{%
\isa{\isaconst{prf{\isacharunderscore}{\kern0pt}derives{\isachardot}{\kern0pt}entails}\ {\isacharparenleft}{\kern0pt}\isaconst{sri{\isacharunderscore}{\kern0pt}host{\isachardot}{\kern0pt}sri{\isacharunderscore}{\kern0pt}derives}\ {\isacharbraceleft}{\kern0pt}{\isadigit{1}}{\isadigit{0}}{\isacharbraceright}{\kern0pt}\ {\isacharparenleft}{\kern0pt}{\isasymlambda}{\isacharunderscore}{\kern0pt}{\isachardot}{\kern0pt}\ {\isadigit{1}}{\isacharparenright}{\kern0pt}\ \isaconst{sgst{\isacharunderscore}{\kern0pt}ante}\ {\isacharparenleft}{\kern0pt}\isaconst{sri{\isacharunderscore}{\kern0pt}tab{\isachardot}{\kern0pt}sgf{\isacharunderscore}{\kern0pt}gfix}\ {\isacharbraceleft}{\kern0pt}{\isadigit{1}}{\isadigit{0}}{\isacharbraceright}{\kern0pt}\ {\isacharparenleft}{\kern0pt}{\isasymlambda}{\isacharunderscore}{\kern0pt}{\isachardot}{\kern0pt}\ {\isadigit{1}}{\isacharparenright}{\kern0pt}{\isacharparenright}{\kern0pt}\ {\isacharparenleft}{\kern0pt}{\isasymlambda}{\isacharunderscore}{\kern0pt}\ {\isacharunderscore}{\kern0pt}{\isachardot}{\kern0pt}\ {\isacharbrackleft}{\kern0pt}{\isacharbrackright}{\kern0pt}{\isacharparenright}{\kern0pt}{\isacharparenright}{\kern0pt}\ {\isacharbraceleft}{\kern0pt}{\isacharbar}{\kern0pt}\isaconst{sri{\isacharunderscore}{\kern0pt}tab{\isachardot}{\kern0pt}sri{\isacharunderscore}{\kern0pt}F}\ {\isadigit{1}}{\isadigit{0}}\ {\isacharbrackleft}{\kern0pt}\isactrlbold n\isavar{n}{\isacharbrackright}{\kern0pt}\ {\isacharparenleft}{\kern0pt}\isactrlbold {\isadigit{0}}\ \isactrlbold {\isacharequal}{\kern0pt}\ \isactrlbold n{\isadigit{1}}{\isacharparenright}{\kern0pt}{\isacharbar}{\kern0pt}{\isacharbraceright}{\kern0pt}\ {\isacharparenleft}{\kern0pt}\isactrlbold {\isadigit{0}}\ \isactrlbold {\isacharequal}{\kern0pt}\ \isactrlbold n{\isadigit{1}}{\isacharparenright}{\kern0pt}\ {\isacharequal}{\kern0pt}\ \isaconst{even}\ \isavar{n}}%
}%
\SNIP{SIGA-Paper-Statements:thm:sgsi-F-set-odd-0}{%
\isakeywordONE{thm}\isamarkupfalse%
\ sgsi{\isacharunderscore}{\kern0pt}F{\isacharunderscore}{\kern0pt}set{\isacharunderscore}{\kern0pt}odd%
\isanewline%
}%
\SNIP{SIGA-Paper-Statements:thm:sgsi-F-set-odd-1}{%
\isa{{\isacharparenleft}{\kern0pt}{\isasymlambda}\isabound{n}{\isachardot}{\kern0pt}\ \isaconst{prf{\isacharunderscore}{\kern0pt}derives{\isachardot}{\kern0pt}entails}\ {\isacharparenleft}{\kern0pt}\isaconst{sri{\isacharunderscore}{\kern0pt}host{\isachardot}{\kern0pt}sri{\isacharunderscore}{\kern0pt}derives}\ {\isacharbraceleft}{\kern0pt}{\isadigit{1}}{\isadigit{0}}{\isacharbraceright}{\kern0pt}\ {\isacharparenleft}{\kern0pt}{\isasymlambda}{\isacharunderscore}{\kern0pt}{\isachardot}{\kern0pt}\ {\isadigit{1}}{\isacharparenright}{\kern0pt}\ \isaconst{sgst{\isacharunderscore}{\kern0pt}ante}\ {\isacharparenleft}{\kern0pt}\isaconst{sri{\isacharunderscore}{\kern0pt}tab{\isachardot}{\kern0pt}sgf{\isacharunderscore}{\kern0pt}gfix}\ {\isacharbraceleft}{\kern0pt}{\isadigit{1}}{\isadigit{0}}{\isacharbraceright}{\kern0pt}\ {\isacharparenleft}{\kern0pt}{\isasymlambda}{\isacharunderscore}{\kern0pt}{\isachardot}{\kern0pt}\ {\isadigit{1}}{\isacharparenright}{\kern0pt}{\isacharparenright}{\kern0pt}\ {\isacharparenleft}{\kern0pt}{\isasymlambda}{\isacharunderscore}{\kern0pt}\ {\isacharunderscore}{\kern0pt}{\isachardot}{\kern0pt}\ {\isacharbrackleft}{\kern0pt}{\isacharbrackright}{\kern0pt}{\isacharparenright}{\kern0pt}{\isacharparenright}{\kern0pt}\ {\isasymemptyset}\ {\isacharparenleft}{\kern0pt}\isaconst{sri{\isacharunderscore}{\kern0pt}tab{\isachardot}{\kern0pt}sri{\isacharunderscore}{\kern0pt}F}\ {\isadigit{1}}{\isadigit{0}}\ {\isacharbrackleft}{\kern0pt}\isactrlbold n\isabound{n}{\isacharbrackright}{\kern0pt}\ {\isacharparenleft}{\kern0pt}\isactrlbold {\isadigit{0}}\ \isactrlbold {\isacharequal}{\kern0pt}\ \isactrlbold n{\isadigit{1}}{\isacharparenright}{\kern0pt}{\isacharparenright}{\kern0pt}{\isacharparenright}{\kern0pt}\ {\isacharequal}{\kern0pt}\ \isaconst{odd}}%
}%
\SNIP{SIGA-Paper-Statements:thm:sgsi-F-set-odd-noX-0}{%
\isakeywordONE{thm}\isamarkupfalse%
\ sgsi{\isacharunderscore}{\kern0pt}F{\isacharunderscore}{\kern0pt}set{\isacharunderscore}{\kern0pt}odd{\isacharunderscore}{\kern0pt}noX%
\isanewline%
}%
\SNIP{SIGA-Paper-Statements:thm:sgsi-F-set-odd-noX-1}{%
\isa{{\isacharparenleft}{\kern0pt}{\isasymlambda}\isabound{n}{\isachardot}{\kern0pt}\ \isaconst{prf{\isacharunderscore}{\kern0pt}derives{\isachardot}{\kern0pt}entails}\ {\isacharparenleft}{\kern0pt}\isaconst{sri{\isacharunderscore}{\kern0pt}host{\isachardot}{\kern0pt}sri{\isacharunderscore}{\kern0pt}derives}\ {\isacharbraceleft}{\kern0pt}{\isadigit{1}}{\isadigit{0}}{\isacharbraceright}{\kern0pt}\ {\isacharparenleft}{\kern0pt}{\isasymlambda}{\isacharunderscore}{\kern0pt}{\isachardot}{\kern0pt}\ {\isadigit{1}}{\isacharparenright}{\kern0pt}\ \isaconst{sgst{\isacharunderscore}{\kern0pt}ante}\ \isaconst{sri{\isacharunderscore}{\kern0pt}noX}\ {\isacharparenleft}{\kern0pt}{\isasymlambda}{\isacharunderscore}{\kern0pt}\ {\isacharunderscore}{\kern0pt}{\isachardot}{\kern0pt}\ {\isacharbrackleft}{\kern0pt}{\isacharbrackright}{\kern0pt}{\isacharparenright}{\kern0pt}{\isacharparenright}{\kern0pt}\ {\isasymemptyset}\ {\isacharparenleft}{\kern0pt}\isaconst{sri{\isacharunderscore}{\kern0pt}tab{\isachardot}{\kern0pt}sri{\isacharunderscore}{\kern0pt}F}\ {\isadigit{1}}{\isadigit{0}}\ {\isacharbrackleft}{\kern0pt}\isactrlbold n\isabound{n}{\isacharbrackright}{\kern0pt}\ {\isacharparenleft}{\kern0pt}\isactrlbold {\isadigit{0}}\ \isactrlbold {\isacharequal}{\kern0pt}\ \isactrlbold n{\isadigit{1}}{\isacharparenright}{\kern0pt}{\isacharparenright}{\kern0pt}{\isacharparenright}{\kern0pt}\ {\isacharequal}{\kern0pt}\ \isaconst{odd}}%
}%
\SNIP{SIGA-Paper-Statements:thm:sgsi-dich-g-0}{%
\isakeywordONE{thm}\isamarkupfalse%
\ sgsi{\isacharunderscore}{\kern0pt}dich{\isacharunderscore}{\kern0pt}g%
\isanewline%
}%
\SNIP{SIGA-Paper-Statements:thm:sgsi-dich-g-1}{%
\isa{\isaconst{prf{\isacharunderscore}{\kern0pt}derives{\isachardot}{\kern0pt}entails}\ {\isacharparenleft}{\kern0pt}\isaconst{sri{\isacharunderscore}{\kern0pt}host{\isachardot}{\kern0pt}sri{\isacharunderscore}{\kern0pt}derives}\ {\isacharbraceleft}{\kern0pt}{\isadigit{1}}{\isadigit{0}}{\isacharbraceright}{\kern0pt}\ {\isacharparenleft}{\kern0pt}{\isasymlambda}{\isacharunderscore}{\kern0pt}{\isachardot}{\kern0pt}\ {\isadigit{1}}{\isacharparenright}{\kern0pt}\ \isaconst{sgst{\isacharunderscore}{\kern0pt}ante}\ {\isacharparenleft}{\kern0pt}\isaconst{sri{\isacharunderscore}{\kern0pt}tab{\isachardot}{\kern0pt}sgf{\isacharunderscore}{\kern0pt}gfix}\ {\isacharbraceleft}{\kern0pt}{\isadigit{1}}{\isadigit{0}}{\isacharbraceright}{\kern0pt}\ {\isacharparenleft}{\kern0pt}{\isasymlambda}{\isacharunderscore}{\kern0pt}{\isachardot}{\kern0pt}\ {\isadigit{1}}{\isacharparenright}{\kern0pt}{\isacharparenright}{\kern0pt}\ {\isacharparenleft}{\kern0pt}{\isasymlambda}{\isacharunderscore}{\kern0pt}\ {\isacharunderscore}{\kern0pt}{\isachardot}{\kern0pt}\ {\isacharbrackleft}{\kern0pt}{\isacharbrackright}{\kern0pt}{\isacharparenright}{\kern0pt}{\isacharparenright}{\kern0pt}\ {\isacharbraceleft}{\kern0pt}{\isacharbar}{\kern0pt}\isaconst{trmVar}\ \isavar{i}\ \isactrlbold N{\isacharbar}{\kern0pt}{\isacharbraceright}{\kern0pt}\ {\isacharparenleft}{\kern0pt}\isaconst{sgst{\isacharunderscore}{\kern0pt}ante}\ {\isadigit{1}}{\isadigit{0}}\ {\isacharbrackleft}{\kern0pt}\isaconst{trmVar}\ \isavar{i}{\isacharbrackright}{\kern0pt}\ \isactrlbold {\isasymor}\ \isaconst{sri{\isacharunderscore}{\kern0pt}tab{\isachardot}{\kern0pt}sri{\isacharunderscore}{\kern0pt}F}\ {\isadigit{1}}{\isadigit{0}}\ {\isacharbrackleft}{\kern0pt}\isaconst{trmVar}\ \isavar{i}{\isacharbrackright}{\kern0pt}\ {\isacharparenleft}{\kern0pt}\isactrlbold {\isadigit{0}}\ \isactrlbold {\isacharequal}{\kern0pt}\ \isactrlbold n{\isadigit{1}}{\isacharparenright}{\kern0pt}{\isacharparenright}{\kern0pt}}%
}%
\SNIP{SIGA-Paper-Statements:thm:sgsi-ntab-0}{%
\isakeywordONE{thm}\isamarkupfalse%
\ sgsi{\isacharunderscore}{\kern0pt}ntab%
\isanewline%
}%
\SNIP{SIGA-Paper-Statements:thm:sgsi-ntab-1}{%
\isa{\isaconst{sri{\isacharunderscore}{\kern0pt}tab}\ \isaconst{sri{\isacharunderscore}{\kern0pt}nlt}\ \isaconst{sri{\isacharunderscore}{\kern0pt}nR}\ {\isacharbraceleft}{\kern0pt}{\isadigit{1}}{\isadigit{0}}{\isacharbraceright}{\kern0pt}\ {\isacharparenleft}{\kern0pt}{\isasymlambda}{\isacharunderscore}{\kern0pt}{\isachardot}{\kern0pt}\ {\isadigit{1}}{\isacharparenright}{\kern0pt}\ {\isacharparenleft}{\kern0pt}{\isasymlambda}{\isacharunderscore}{\kern0pt}{\isachardot}{\kern0pt}\ {\isadigit{0}}{\isacharparenright}{\kern0pt}\ \isaconst{sgsi{\isacharunderscore}{\kern0pt}nante}}%
}%
\SNIP{SIGA-Paper-Statements:thm:sgsi-nconsistent-0}{%
\isakeywordONE{thm}\isamarkupfalse%
\ sgsi{\isacharunderscore}{\kern0pt}nconsistent%
\isanewline%
}%
\SNIP{SIGA-Paper-Statements:thm:sgsi-nconsistent-1}{%
\isa{{\isasymnot}\ \isaconst{prf{\isacharunderscore}{\kern0pt}derives{\isachardot}{\kern0pt}entails}\ {\isacharparenleft}{\kern0pt}\isaconst{sri{\isacharunderscore}{\kern0pt}host{\isachardot}{\kern0pt}sri{\isacharunderscore}{\kern0pt}derives}\ {\isacharbraceleft}{\kern0pt}{\isadigit{1}}{\isadigit{0}}{\isacharbraceright}{\kern0pt}\ {\isacharparenleft}{\kern0pt}{\isasymlambda}{\isacharunderscore}{\kern0pt}{\isachardot}{\kern0pt}\ {\isadigit{1}}{\isacharparenright}{\kern0pt}\ \isaconst{sgsi{\isacharunderscore}{\kern0pt}nante}\ \isaconst{sri{\isacharunderscore}{\kern0pt}noX}\ {\isacharparenleft}{\kern0pt}{\isasymlambda}{\isacharunderscore}{\kern0pt}\ {\isacharunderscore}{\kern0pt}{\isachardot}{\kern0pt}\ {\isacharbrackleft}{\kern0pt}{\isacharbrackright}{\kern0pt}{\isacharparenright}{\kern0pt}{\isacharparenright}{\kern0pt}\ {\isasymemptyset}\ {\isacharparenleft}{\kern0pt}\isactrlbold {\isadigit{0}}\ \isactrlbold {\isacharequal}{\kern0pt}\ \isactrlbold n{\isadigit{1}}{\isacharparenright}{\kern0pt}}%
}%
\SNIP{SIGA-Paper-Statements:thm:sgsi-nconsistent-gfix-0}{%
\isakeywordONE{thm}\isamarkupfalse%
\ sgsi{\isacharunderscore}{\kern0pt}nconsistent{\isacharunderscore}{\kern0pt}gfix%
\isanewline%
}%
\SNIP{SIGA-Paper-Statements:thm:sgsi-nconsistent-gfix-1}{%
\isa{{\isasymnot}\ \isaconst{prf{\isacharunderscore}{\kern0pt}derives{\isachardot}{\kern0pt}entails}\ {\isacharparenleft}{\kern0pt}\isaconst{sri{\isacharunderscore}{\kern0pt}host{\isachardot}{\kern0pt}sri{\isacharunderscore}{\kern0pt}derives}\ {\isacharbraceleft}{\kern0pt}{\isadigit{1}}{\isadigit{0}}{\isacharbraceright}{\kern0pt}\ {\isacharparenleft}{\kern0pt}{\isasymlambda}{\isacharunderscore}{\kern0pt}{\isachardot}{\kern0pt}\ {\isadigit{1}}{\isacharparenright}{\kern0pt}\ \isaconst{sgsi{\isacharunderscore}{\kern0pt}nante}\ {\isacharparenleft}{\kern0pt}\isaconst{sri{\isacharunderscore}{\kern0pt}tab{\isachardot}{\kern0pt}sgf{\isacharunderscore}{\kern0pt}gfix}\ {\isacharbraceleft}{\kern0pt}{\isadigit{1}}{\isadigit{0}}{\isacharbraceright}{\kern0pt}\ {\isacharparenleft}{\kern0pt}{\isasymlambda}{\isacharunderscore}{\kern0pt}{\isachardot}{\kern0pt}\ {\isadigit{1}}{\isacharparenright}{\kern0pt}{\isacharparenright}{\kern0pt}\ {\isacharparenleft}{\kern0pt}{\isasymlambda}{\isacharunderscore}{\kern0pt}\ {\isacharunderscore}{\kern0pt}{\isachardot}{\kern0pt}\ {\isacharbrackleft}{\kern0pt}{\isacharbrackright}{\kern0pt}{\isacharparenright}{\kern0pt}{\isacharparenright}{\kern0pt}\ {\isasymemptyset}\ {\isacharparenleft}{\kern0pt}\isactrlbold {\isadigit{0}}\ \isactrlbold {\isacharequal}{\kern0pt}\ \isactrlbold n{\isadigit{1}}{\isacharparenright}{\kern0pt}}%
}%
\SNIP{SIGA-Paper-Statements:thm:sgsiB-def-0}{%
\isakeywordONE{thm}\isamarkupfalse%
\ sgsiB{\isacharunderscore}{\kern0pt}def%
\isanewline%
}%
\SNIP{SIGA-Paper-Statements:thm:sgsiB-def-1}{%
\isa{\isaconst{sgsiB}\ \isavar{Q}\ \isavar{n}\ {\isasymequiv}\ {\isasymnot}\ {\isacharparenleft}{\kern0pt}{\isasymforall}\isabound{y}{\isacharless}{\kern0pt}\isavar{n}{\isachardot}{\kern0pt}\ \isaconst{Suc}\ \isabound{y}\ {\isacharequal}{\kern0pt}\ \isavar{n}\ {\isasymlongrightarrow}\ \isavar{Q}\ \isabound{y}{\isacharparenright}{\kern0pt}}%
}%
\SNIP{SIGA-Paper-Statements:thm:sgsi-unfold-unique-0}{%
\isakeywordONE{thm}\isamarkupfalse%
\ sgsi{\isacharunderscore}{\kern0pt}unfold{\isacharunderscore}{\kern0pt}unique%
\isanewline%
}%
\SNIP{SIGA-Paper-Statements:thm:sgsi-unfold-unique-1}{%
\isa{{\isacharparenleft}{\kern0pt}{\isasymforall}\isabound{n}{\isachardot}{\kern0pt}\ \isavar{Q}\ \isabound{n}\ {\isacharequal}{\kern0pt}\ \isaconst{sgsiB}\ \isavar{Q}\ \isabound{n}{\isacharparenright}{\kern0pt}\ {\isacharequal}{\kern0pt}\ {\isacharparenleft}{\kern0pt}\isavar{Q}\ {\isacharequal}{\kern0pt}\ \isaconst{odd}{\isacharparenright}{\kern0pt}}%
}%
\SNIP{SIGA-Paper-Statements:thm:sgsi-B-antitone-0}{%
\isakeywordONE{thm}\isamarkupfalse%
\ sgsi{\isacharunderscore}{\kern0pt}B{\isacharunderscore}{\kern0pt}antitone%
\isanewline%
}%
\SNIP{SIGA-Paper-Statements:thm:sgsi-B-antitone-1}{%
\isa{\isavar{Q}\ {\isasymle}\ \isavar{Q{\isacharprime}{\kern0pt}}\ {\isasymLongrightarrow}\ \isaconst{sgsiB}\ \isavar{Q{\isacharprime}{\kern0pt}}\ {\isasymle}\ \isaconst{sgsiB}\ \isavar{Q}}%
}%
\SNIP{SIGA-Paper-Statements:thm:sgsi-prefix-not1-0}{%
\isakeywordONE{thm}\isamarkupfalse%
\ sgsi{\isacharunderscore}{\kern0pt}prefix{\isacharunderscore}{\kern0pt}not{\isadigit{1}}%
\isanewline%
}%
\SNIP{SIGA-Paper-Statements:thm:sgsi-prefix-not1-1}{%
\isa{\isaconst{sgsiB}\ {\isacharparenleft}{\kern0pt}{\isasymlambda}\isabound{n}{\isachardot}{\kern0pt}\ \isabound{n}\ {\isasymnoteq}\ {\isadigit{1}}{\isacharparenright}{\kern0pt}\ {\isasymle}\ {\isacharparenleft}{\kern0pt}{\isasymlambda}\isabound{n}{\isachardot}{\kern0pt}\ \isabound{n}\ {\isasymnoteq}\ {\isadigit{1}}{\isacharparenright}{\kern0pt}\ {\isasymand}\ {\isasymnot}\ \isaconst{odd}\ {\isasymle}\ {\isacharparenleft}{\kern0pt}{\isasymlambda}\isabound{n}{\isachardot}{\kern0pt}\ \isabound{n}\ {\isasymnoteq}\ {\isadigit{1}}{\isacharparenright}{\kern0pt}}%
}%
\SNIP{SIGA-Paper-Statements:context:sri-sound+2-0}{%
\isakeywordONE{context}\isamarkupfalse%
\ sri{\isacharunderscore}{\kern0pt}sound%
}%
\SNIP{SIGA-Paper-Statements:thm:sri-prf-sound+1-0}{%
\isakeywordONE{thm}\isamarkupfalse%
\ sri{\isacharunderscore}{\kern0pt}prf{\isacharunderscore}{\kern0pt}sound%
\isanewline%
}%
\SNIP{SIGA-Paper-Statements:thm:sri-prf-sound+1-1}{%
\isa{{\isasymlbrakk}\isaconst{sri{\isacharunderscore}{\kern0pt}sound}\ \isavar{slt}\ \isavar{sR}\ \isavar{E}\ \isavar{ar}\ \isavar{lv}\ \isavar{ante}\ \isavar{X}{\isacharsemicolon}{\kern0pt}\ \isaconst{prf{\isacharunderscore}{\kern0pt}derives{\isachardot}{\kern0pt}valid}\ {\isacharparenleft}{\kern0pt}\isaconst{sri{\isacharunderscore}{\kern0pt}host{\isachardot}{\kern0pt}sri{\isacharunderscore}{\kern0pt}derives}\ \isavar{E}\ \isavar{ar}\ \isavar{ante}\ \isavar{X}\ {\isacharparenleft}{\kern0pt}{\isasymlambda}{\isacharunderscore}{\kern0pt}\ {\isacharunderscore}{\kern0pt}{\isachardot}{\kern0pt}\ {\isacharbrackleft}{\kern0pt}{\isacharbrackright}{\kern0pt}{\isacharparenright}{\kern0pt}{\isacharparenright}{\kern0pt}\ \isavar{P}{\isacharsemicolon}{\kern0pt}\ \isavar{P}\ {\isasymC}{\isasymlbrakk}\isavar{H}\ {\isasymturnstile}\ \isavar{c}{\isasymrbrakk}{\isacharsemicolon}{\kern0pt}\ \isaconst{wfcW}\ {\isacharparenleft}{\kern0pt}\isaconst{wftx}\ \isavar{E}{\isacharparenright}{\kern0pt}\ \isavar{H}{\isasymrbrakk}\ {\isasymLongrightarrow}\ \isaconst{sri{\isacharunderscore}{\kern0pt}host{\isachardot}{\kern0pt}sri{\isacharunderscore}{\kern0pt}owsjt}\ \isavar{slt}\ \isavar{E}\ \isavar{ar}\ \isavar{lv}\ \isavar{ante}\ \isavar{X}\ {\isacharparenleft}{\kern0pt}{\isasymlambda}{\isacharunderscore}{\kern0pt}\ {\isacharunderscore}{\kern0pt}{\isachardot}{\kern0pt}\ {\isacharbrackleft}{\kern0pt}{\isacharbrackright}{\kern0pt}{\isacharparenright}{\kern0pt}\ \isavar{H}\ \isavar{c}}%
}%
\SNIP{SIGA-Paper-Statements:thm:sri-ent-sound-at+1-0}{%
\isakeywordONE{thm}\isamarkupfalse%
\ sri{\isacharunderscore}{\kern0pt}ent{\isacharunderscore}{\kern0pt}sound{\isacharunderscore}{\kern0pt}at%
\isanewline%
}%
\SNIP{SIGA-Paper-Statements:thm:sri-ent-sound-at+1-1}{%
\isa{{\isasymlbrakk}\isaconst{sri{\isacharunderscore}{\kern0pt}sound}\ \isavar{slt}\ \isavar{sR}\ \isavar{E}\ \isavar{ar}\ \isavar{lv}\ \isavar{ante}\ \isavar{X}{\isacharsemicolon}{\kern0pt}\ \isaconst{prf{\isacharunderscore}{\kern0pt}derives{\isachardot}{\kern0pt}entails}\ {\isacharparenleft}{\kern0pt}\isaconst{sri{\isacharunderscore}{\kern0pt}host{\isachardot}{\kern0pt}sri{\isacharunderscore}{\kern0pt}derives}\ \isavar{E}\ \isavar{ar}\ \isavar{ante}\ \isavar{X}\ \isavar{b}{\isacharparenright}{\kern0pt}\ \isavar{H}\ \isavar{c}{\isacharsemicolon}{\kern0pt}\ \isaconst{wfcW}\ {\isacharparenleft}{\kern0pt}\isaconst{wftx}\ \isavar{E}{\isacharparenright}{\kern0pt}\ \isavar{H}{\isasymrbrakk}\ {\isasymLongrightarrow}\ \isaconst{sri{\isacharunderscore}{\kern0pt}host{\isachardot}{\kern0pt}sri{\isacharunderscore}{\kern0pt}owsjt}\ \isavar{slt}\ \isavar{E}\ \isavar{ar}\ \isavar{lv}\ \isavar{ante}\ \isavar{X}\ {\isacharparenleft}{\kern0pt}{\isasymlambda}{\isacharunderscore}{\kern0pt}\ {\isacharunderscore}{\kern0pt}{\isachardot}{\kern0pt}\ {\isacharbrackleft}{\kern0pt}{\isacharbrackright}{\kern0pt}{\isacharparenright}{\kern0pt}\ \isavar{H}\ \isavar{c}}%
}%
\SNIP{SIGA-Paper-Statements:context:sri-host0+3-0}{%
\isakeywordONE{context}\isamarkupfalse%
\ sri{\isacharunderscore}{\kern0pt}host{\isadigit{0}}%
}%
\SNIP{SIGA-Paper-Statements:thm:sri-I-sound+1-0}{%
\isakeywordONE{thm}\isamarkupfalse%
\ sri{\isacharunderscore}{\kern0pt}I{\isacharunderscore}{\kern0pt}sound%
\isanewline%
}%
\SNIP{SIGA-Paper-Statements:thm:sri-I-sound+1-1}{%
\isa{{\isasymlbrakk}\isaconst{sri{\isacharunderscore}{\kern0pt}host{\isadigit{0}}}\ \isavar{slt}\ \isavar{sR}\ \isavar{E}\ \isavar{ar}\ \isavar{lv}\ \isavar{ante}\ \isavar{X}{\isacharsemicolon}{\kern0pt}\ \isavar{k}\ {\isasymin}\ \isavar{E}{\isacharsemicolon}{\kern0pt}\ \isaconst{length}\ \isavar{ts}\ {\isacharequal}{\kern0pt}\ \isavar{ar}\ \isavar{k}{\isacharsemicolon}{\kern0pt}\ \isaconst{wfcW}\ {\isacharparenleft}{\kern0pt}\isaconst{wftx}\ \isavar{E}{\isacharparenright}{\kern0pt}\ \isavar{{\isasymGamma}}{\isacharsemicolon}{\kern0pt}\ {\isasymforall}\isabound{t}{\isasymin}\isaconst{set}\ \isavar{ts}{\isachardot}{\kern0pt}\ \isaconst{prf{\isacharunderscore}{\kern0pt}derives{\isachardot}{\kern0pt}entails}\ {\isacharparenleft}{\kern0pt}\isaconst{sri{\isacharunderscore}{\kern0pt}host{\isachardot}{\kern0pt}sri{\isacharunderscore}{\kern0pt}derives}\ \isavar{E}\ \isavar{ar}\ \isavar{ante}\ \isavar{X}\ {\isacharparenleft}{\kern0pt}{\isasymlambda}{\isacharunderscore}{\kern0pt}\ {\isacharunderscore}{\kern0pt}{\isachardot}{\kern0pt}\ {\isacharbrackleft}{\kern0pt}{\isacharbrackright}{\kern0pt}{\isacharparenright}{\kern0pt}{\isacharparenright}{\kern0pt}\ \isavar{{\isasymGamma}}\ {\isacharparenleft}{\kern0pt}\isabound{t}\ \isactrlbold N{\isacharparenright}{\kern0pt}{\isacharsemicolon}{\kern0pt}\ {\isasymforall}\isabound{t}{\isasymin}\isaconst{set}\ \isavar{ts}{\isachardot}{\kern0pt}\ \isaconst{sri{\isacharunderscore}{\kern0pt}host{\isachardot}{\kern0pt}sri{\isacharunderscore}{\kern0pt}owsjt}\ \isavar{slt}\ \isavar{E}\ \isavar{ar}\ \isavar{lv}\ \isavar{ante}\ \isavar{X}\ {\isacharparenleft}{\kern0pt}{\isasymlambda}{\isacharunderscore}{\kern0pt}\ {\isacharunderscore}{\kern0pt}{\isachardot}{\kern0pt}\ {\isacharbrackleft}{\kern0pt}{\isacharbrackright}{\kern0pt}{\isacharparenright}{\kern0pt}\ \isavar{{\isasymGamma}}\ {\isacharparenleft}{\kern0pt}\isabound{t}\ \isactrlbold N{\isacharparenright}{\kern0pt}{\isacharsemicolon}{\kern0pt}\ \isaconst{prf{\isacharunderscore}{\kern0pt}derives{\isachardot}{\kern0pt}entails}\ {\isacharparenleft}{\kern0pt}\isaconst{sri{\isacharunderscore}{\kern0pt}host{\isachardot}{\kern0pt}sri{\isacharunderscore}{\kern0pt}derives}\ \isavar{E}\ \isavar{ar}\ \isavar{ante}\ \isavar{X}\ {\isacharparenleft}{\kern0pt}{\isasymlambda}{\isacharunderscore}{\kern0pt}\ {\isacharunderscore}{\kern0pt}{\isachardot}{\kern0pt}\ {\isacharbrackleft}{\kern0pt}{\isacharbrackright}{\kern0pt}{\isacharparenright}{\kern0pt}{\isacharparenright}{\kern0pt}\ {\isacharparenleft}{\kern0pt}\isavar{ante}\ \isavar{k}\ \isavar{ts}\ {\isasymtriangleright}\ \isavar{{\isasymGamma}}{\isacharparenright}{\kern0pt}\ \isavar{b}{\isacharsemicolon}{\kern0pt}\ \isaconst{sri{\isacharunderscore}{\kern0pt}host{\isachardot}{\kern0pt}sri{\isacharunderscore}{\kern0pt}owsjt}\ \isavar{slt}\ \isavar{E}\ \isavar{ar}\ \isavar{lv}\ \isavar{ante}\ \isavar{X}\ {\isacharparenleft}{\kern0pt}{\isasymlambda}{\isacharunderscore}{\kern0pt}\ {\isacharunderscore}{\kern0pt}{\isachardot}{\kern0pt}\ {\isacharbrackleft}{\kern0pt}{\isacharbrackright}{\kern0pt}{\isacharparenright}{\kern0pt}\ {\isacharparenleft}{\kern0pt}\isavar{ante}\ \isavar{k}\ \isavar{ts}\ {\isasymtriangleright}\ \isavar{{\isasymGamma}}{\isacharparenright}{\kern0pt}\ \isavar{b}{\isasymrbrakk}\ {\isasymLongrightarrow}\ \isaconst{sri{\isacharunderscore}{\kern0pt}host{\isachardot}{\kern0pt}sri{\isacharunderscore}{\kern0pt}owsjt}\ \isavar{slt}\ \isavar{E}\ \isavar{ar}\ \isavar{lv}\ \isavar{ante}\ \isavar{X}\ {\isacharparenleft}{\kern0pt}{\isasymlambda}{\isacharunderscore}{\kern0pt}\ {\isacharunderscore}{\kern0pt}{\isachardot}{\kern0pt}\ {\isacharbrackleft}{\kern0pt}{\isacharbrackright}{\kern0pt}{\isacharparenright}{\kern0pt}\ \isavar{{\isasymGamma}}\ {\isacharparenleft}{\kern0pt}\isaconst{sri{\isacharunderscore}{\kern0pt}F}\ \isavar{k}\ \isavar{ts}\ \isavar{b}{\isacharparenright}{\kern0pt}}%
}%
\SNIP{SIGA-Paper-Statements:context:sri-hostv0+3-0}{%
\isakeywordONE{context}\isamarkupfalse%
\ sri{\isacharunderscore}{\kern0pt}hostv{\isadigit{0}}%
}%
\SNIP{SIGA-Paper-Statements:thm:sri-E-sound+1-0}{%
\isakeywordONE{thm}\isamarkupfalse%
\ sri{\isacharunderscore}{\kern0pt}E{\isacharunderscore}{\kern0pt}sound%
\isanewline%
}%
\SNIP{SIGA-Paper-Statements:thm:sri-E-sound+1-1}{%
\isa{{\isasymlbrakk}\isaconst{sri{\isacharunderscore}{\kern0pt}hostv{\isadigit{0}}}\ \isavar{slt}\ \isavar{sR}\ \isavar{E}\ \isavar{ar}\ \isavar{lv}\ \isavar{ante}\ \isavar{X}{\isacharsemicolon}{\kern0pt}\ \isavar{k}\ {\isasymin}\ \isavar{E}{\isacharsemicolon}{\kern0pt}\ \isaconst{length}\ \isavar{ts}\ {\isacharequal}{\kern0pt}\ \isavar{ar}\ \isavar{k}{\isacharsemicolon}{\kern0pt}\ \isaconst{prf{\isacharunderscore}{\kern0pt}derives{\isachardot}{\kern0pt}entails}\ {\isacharparenleft}{\kern0pt}\isaconst{sri{\isacharunderscore}{\kern0pt}host{\isachardot}{\kern0pt}sri{\isacharunderscore}{\kern0pt}derives}\ \isavar{E}\ \isavar{ar}\ \isavar{ante}\ \isavar{X}\ {\isacharparenleft}{\kern0pt}{\isasymlambda}{\isacharunderscore}{\kern0pt}\ {\isacharunderscore}{\kern0pt}{\isachardot}{\kern0pt}\ {\isacharbrackleft}{\kern0pt}{\isacharbrackright}{\kern0pt}{\isacharparenright}{\kern0pt}{\isacharparenright}{\kern0pt}\ \isavar{{\isasymGamma}}\ {\isacharparenleft}{\kern0pt}\isaconst{sri{\isacharunderscore}{\kern0pt}F}\ \isavar{k}\ \isavar{ts}\ \isavar{b}{\isacharparenright}{\kern0pt}{\isacharsemicolon}{\kern0pt}\ \isaconst{sri{\isacharunderscore}{\kern0pt}host{\isachardot}{\kern0pt}sri{\isacharunderscore}{\kern0pt}owsjt}\ \isavar{slt}\ \isavar{E}\ \isavar{ar}\ \isavar{lv}\ \isavar{ante}\ \isavar{X}\ {\isacharparenleft}{\kern0pt}{\isasymlambda}{\isacharunderscore}{\kern0pt}\ {\isacharunderscore}{\kern0pt}{\isachardot}{\kern0pt}\ {\isacharbrackleft}{\kern0pt}{\isacharbrackright}{\kern0pt}{\isacharparenright}{\kern0pt}\ \isavar{{\isasymGamma}}\ {\isacharparenleft}{\kern0pt}\isaconst{sri{\isacharunderscore}{\kern0pt}F}\ \isavar{k}\ \isavar{ts}\ \isavar{b}{\isacharparenright}{\kern0pt}{\isacharsemicolon}{\kern0pt}\ \isaconst{sri{\isacharunderscore}{\kern0pt}host{\isachardot}{\kern0pt}sri{\isacharunderscore}{\kern0pt}owsjt}\ \isavar{slt}\ \isavar{E}\ \isavar{ar}\ \isavar{lv}\ \isavar{ante}\ \isavar{X}\ {\isacharparenleft}{\kern0pt}{\isasymlambda}{\isacharunderscore}{\kern0pt}\ {\isacharunderscore}{\kern0pt}{\isachardot}{\kern0pt}\ {\isacharbrackleft}{\kern0pt}{\isacharbrackright}{\kern0pt}{\isacharparenright}{\kern0pt}\ \isavar{{\isasymGamma}}\ {\isacharparenleft}{\kern0pt}\isavar{ante}\ \isavar{k}\ \isavar{ts}{\isacharparenright}{\kern0pt}{\isasymrbrakk}\ {\isasymLongrightarrow}\ \isaconst{sri{\isacharunderscore}{\kern0pt}host{\isachardot}{\kern0pt}sri{\isacharunderscore}{\kern0pt}owsjt}\ \isavar{slt}\ \isavar{E}\ \isavar{ar}\ \isavar{lv}\ \isavar{ante}\ \isavar{X}\ {\isacharparenleft}{\kern0pt}{\isasymlambda}{\isacharunderscore}{\kern0pt}\ {\isacharunderscore}{\kern0pt}{\isachardot}{\kern0pt}\ {\isacharbrackleft}{\kern0pt}{\isacharbrackright}{\kern0pt}{\isacharparenright}{\kern0pt}\ \isavar{{\isasymGamma}}\ \isavar{b}}%
}%
\SNIP{SIGA-Paper-Statements:thm:sri-E-step+1-0}{%
\isakeywordONE{thm}\isamarkupfalse%
\ sri{\isacharunderscore}{\kern0pt}E{\isacharunderscore}{\kern0pt}step%
\isanewline%
}%
\SNIP{SIGA-Paper-Statements:thm:sri-E-step+1-1}{%
\isa{{\isasymlbrakk}\isaconst{sri{\isacharunderscore}{\kern0pt}hostv{\isadigit{0}}}\ \isavar{slt}\ \isavar{sR}\ \isavar{E}\ \isavar{ar}\ \isavar{lv}\ \isavar{ante}\ \isavar{X}{\isacharsemicolon}{\kern0pt}\ \isaconst{prf{\isacharunderscore}{\kern0pt}derives{\isachardot}{\kern0pt}valid}\ {\isacharparenleft}{\kern0pt}\isaconst{sri{\isacharunderscore}{\kern0pt}host{\isachardot}{\kern0pt}sri{\isacharunderscore}{\kern0pt}derives}\ \isavar{E}\ \isavar{ar}\ \isavar{ante}\ \isavar{X}\ {\isacharparenleft}{\kern0pt}{\isasymlambda}{\isacharunderscore}{\kern0pt}\ {\isacharunderscore}{\kern0pt}{\isachardot}{\kern0pt}\ {\isacharbrackleft}{\kern0pt}{\isacharbrackright}{\kern0pt}{\isacharparenright}{\kern0pt}{\isacharparenright}{\kern0pt}\ \isavar{P{\isacharprime}{\kern0pt}}{\isacharsemicolon}{\kern0pt}\ \isaconst{sri{\isacharunderscore}{\kern0pt}tab{\isachardot}{\kern0pt}sri{\isacharunderscore}{\kern0pt}E}\ \isavar{E}\ \isavar{ar}\ \isavar{ante}\ \isavar{P{\isacharprime}{\kern0pt}}\ \isavar{H}\ \isavar{c}{\isacharsemicolon}{\kern0pt}\ {\isasymAnd}\isabound{H}\ \isabound{c}{\isachardot}{\kern0pt}\ {\isasymlbrakk}\isavar{P{\isacharprime}{\kern0pt}}\ {\isasymC}{\isasymlbrakk}\isabound{H}\ {\isasymturnstile}\ \isabound{c}{\isasymrbrakk}{\isacharsemicolon}{\kern0pt}\ \isaconst{wfcW}\ {\isacharparenleft}{\kern0pt}\isaconst{wftx}\ \isavar{E}{\isacharparenright}{\kern0pt}\ \isabound{H}{\isasymrbrakk}\ {\isasymLongrightarrow}\ \isaconst{sri{\isacharunderscore}{\kern0pt}host{\isachardot}{\kern0pt}sri{\isacharunderscore}{\kern0pt}owsjt}\ \isavar{slt}\ \isavar{E}\ \isavar{ar}\ \isavar{lv}\ \isavar{ante}\ \isavar{X}\ {\isacharparenleft}{\kern0pt}{\isasymlambda}{\isacharunderscore}{\kern0pt}\ {\isacharunderscore}{\kern0pt}{\isachardot}{\kern0pt}\ {\isacharbrackleft}{\kern0pt}{\isacharbrackright}{\kern0pt}{\isacharparenright}{\kern0pt}\ \isabound{H}\ \isabound{c}{\isacharsemicolon}{\kern0pt}\ \isaconst{wfcW}\ {\isacharparenleft}{\kern0pt}\isaconst{wftx}\ \isavar{E}{\isacharparenright}{\kern0pt}\ \isavar{H}{\isasymrbrakk}\ {\isasymLongrightarrow}\ \isaconst{sri{\isacharunderscore}{\kern0pt}host{\isachardot}{\kern0pt}sri{\isacharunderscore}{\kern0pt}owsjt}\ \isavar{slt}\ \isavar{E}\ \isavar{ar}\ \isavar{lv}\ \isavar{ante}\ \isavar{X}\ {\isacharparenleft}{\kern0pt}{\isasymlambda}{\isacharunderscore}{\kern0pt}\ {\isacharunderscore}{\kern0pt}{\isachardot}{\kern0pt}\ {\isacharbrackleft}{\kern0pt}{\isacharbrackright}{\kern0pt}{\isacharparenright}{\kern0pt}\ \isavar{H}\ \isavar{c}}%
}%
\SNIP{SIGA-Paper-Statements:context:sri-hostv+1-0}{%
\isakeywordONE{context}\isamarkupfalse%
\ sri{\isacharunderscore}{\kern0pt}hostv%
}%
\SNIP{SIGA-Paper-Statements:thm:sri-lvl-down+1-0}{%
\isakeywordONE{thm}\isamarkupfalse%
\ sri{\isacharunderscore}{\kern0pt}lvl{\isacharunderscore}{\kern0pt}down%
\isanewline%
}%
\SNIP{SIGA-Paper-Statements:thm:sri-lvl-down+1-1}{%
\isa{{\isasymlbrakk}\isaconst{sri{\isacharunderscore}{\kern0pt}hostv}\ \isavar{slt}\ \isavar{sR}\ \isavar{E}\ \isavar{ar}\ \isavar{lv}\ \isavar{ante}\ \isavar{X}{\isacharsemicolon}{\kern0pt}\ \isavar{k}\ {\isasymin}\ \isavar{E}{\isacharsemicolon}{\kern0pt}\ \isaconst{length}\ \isavar{ns}\ {\isacharequal}{\kern0pt}\ \isavar{ar}\ \isavar{k}{\isacharsemicolon}{\kern0pt}\ \isaconst{sri{\isacharunderscore}{\kern0pt}host{\isachardot}{\kern0pt}rko}\ \isavar{E}\ \isavar{ar}\ \isavar{lv}\ \isavar{ante}\ \isavar{X}\ \isavar{bnd}\ {\isacharparenleft}{\kern0pt}\isaconst{sri{\isacharunderscore}{\kern0pt}host{\isachardot}{\kern0pt}sri{\isacharunderscore}{\kern0pt}L}\ \isavar{slt}\ \isavar{E}\ \isavar{ar}\ \isavar{lv}\ \isavar{ante}\ \isavar{X}\ \isavar{bnd}{\isacharparenright}{\kern0pt}\ {\isacharparenleft}{\kern0pt}{\isasymlambda}{\isacharunderscore}{\kern0pt}{\isachardot}{\kern0pt}\ \isaconst{True}{\isacharparenright}{\kern0pt}\ \isavar{s}\ {\isacharparenleft}{\kern0pt}\isavar{ante}\ \isavar{k}\ {\isacharparenleft}{\kern0pt}\isaconst{map}\ \isaconst{trm{\isacharunderscore}{\kern0pt}num}\ \isavar{ns}{\isacharparenright}{\kern0pt}{\isacharparenright}{\kern0pt}\ {\isasymlbrace}\isaconst{True}{\isasymrbrace}{\isasymrbrakk}\ {\isasymLongrightarrow}\ \isaconst{sri{\isacharunderscore}{\kern0pt}host{\isachardot}{\kern0pt}sri{\isacharunderscore}{\kern0pt}L}\ \isavar{slt}\ \isavar{E}\ \isavar{ar}\ \isavar{lv}\ \isavar{ante}\ \isavar{X}\ \isavar{bnd}\ {\isacharparenleft}{\kern0pt}\isavar{lv}\ \isavar{k}{\isacharparenright}{\kern0pt}\ {\isacharparenleft}{\kern0pt}\isavar{ante}\ \isavar{k}\ {\isacharparenleft}{\kern0pt}\isaconst{map}\ \isaconst{trm{\isacharunderscore}{\kern0pt}num}\ \isavar{ns}{\isacharparenright}{\kern0pt}{\isacharparenright}{\kern0pt}}%
}%
\SNIP{SIGA-Paper-Statements:thm:sri-gd-down+1-0}{%
\isakeywordONE{thm}\isamarkupfalse%
\ sri{\isacharunderscore}{\kern0pt}gd{\isacharunderscore}{\kern0pt}down%
\isanewline%
}%
\SNIP{SIGA-Paper-Statements:thm:sri-gd-down+1-1}{%
\isa{{\isasymlbrakk}\isaconst{sri{\isacharunderscore}{\kern0pt}hostv}\ \isavar{slt}\ \isavar{sR}\ \isavar{E}\ \isavar{ar}\ \isavar{lv}\ \isavar{ante}\ \isavar{X}{\isacharsemicolon}{\kern0pt}\ {\isasymAnd}\isabound{j}{\isachardot}{\kern0pt}\ \isavar{lv}\ \isabound{j}\ {\isasymle}\ \isavar{rz}\ {\isasymLongrightarrow}\ \isavar{Kp}\ \isabound{j}{\isacharsemicolon}{\kern0pt}\ {\isasymAnd}\isabound{k}\ \isabound{ns}{\isachardot}{\kern0pt}\ {\isasymlbrakk}\isabound{k}\ {\isasymin}\ \isavar{E}{\isacharsemicolon}{\kern0pt}\ \isaconst{length}\ \isabound{ns}\ {\isacharequal}{\kern0pt}\ \isavar{ar}\ \isabound{k}{\isacharsemicolon}{\kern0pt}\ \isaconst{sri{\isacharunderscore}{\kern0pt}host{\isachardot}{\kern0pt}sri{\isacharunderscore}{\kern0pt}lowN}\ \isavar{slt}\ \isavar{ar}\ \isavar{lv}\ \isavar{rz}\ \isavar{{\isasymbeta}}\ \isabound{k}\ \isabound{ns}{\isacharsemicolon}{\kern0pt}\ \isavar{Llow}\ {\isacharparenleft}{\kern0pt}\isavar{lv}\ \isabound{k}{\isacharparenright}{\kern0pt}\ {\isacharparenleft}{\kern0pt}\isavar{ante}\ \isabound{k}\ {\isacharparenleft}{\kern0pt}\isaconst{map}\ \isaconst{trm{\isacharunderscore}{\kern0pt}num}\ \isabound{ns}{\isacharparenright}{\kern0pt}{\isacharparenright}{\kern0pt}{\isasymrbrakk}\ {\isasymLongrightarrow}\ \isavar{Ltop}\ {\isacharparenleft}{\kern0pt}\isavar{lv}\ \isabound{k}{\isacharparenright}{\kern0pt}\ {\isacharparenleft}{\kern0pt}\isavar{ante}\ \isabound{k}\ {\isacharparenleft}{\kern0pt}\isaconst{map}\ \isaconst{trm{\isacharunderscore}{\kern0pt}num}\ \isabound{ns}{\isacharparenright}{\kern0pt}{\isacharparenright}{\kern0pt}{\isacharsemicolon}{\kern0pt}\ \isaconst{sri{\isacharunderscore}{\kern0pt}host{\isachardot}{\kern0pt}rkh}\ \isavar{E}\ \isavar{ar}\ \isavar{lv}\ \isavar{ante}\ \isavar{X}\ \isavar{bnd}\ \isavar{Ltop}\ {\isacharparenleft}{\kern0pt}{\isasymlambda}{\isacharunderscore}{\kern0pt}{\isachardot}{\kern0pt}\ \isaconst{True}{\isacharparenright}{\kern0pt}\ \isavar{s}\ \isavar{t}\ \isavar{w}{\isasymrbrakk}\ {\isasymLongrightarrow}\ \isaconst{sri{\isacharunderscore}{\kern0pt}gd}\ \isavar{slt}\ \isavar{sR}\ \isavar{E}\ \isavar{lv}\ \isavar{ar}\ \isavar{rz}\ \isavar{{\isasymbeta}}\ {\isacharbraceleft}{\kern0pt}{\isacharbraceright}{\kern0pt}\ {\isacharbraceleft}{\kern0pt}{\isacharbraceright}{\kern0pt}\ \isavar{t}\ {\isasymlongrightarrow}\ {\isacharparenleft}{\kern0pt}{\isasymexists}\isabound{s{\isacharprime}{\kern0pt}}{\isachardot}{\kern0pt}\ \isaconst{sri{\isacharunderscore}{\kern0pt}host{\isachardot}{\kern0pt}rkh}\ \isavar{E}\ \isavar{ar}\ \isavar{lv}\ \isavar{ante}\ \isavar{X}\ \isavar{bnd}\ \isavar{Llow}\ \isavar{Kp}\ \isabound{s{\isacharprime}{\kern0pt}}\ \isavar{t}\ \isavar{w}{\isacharparenright}{\kern0pt}\ {\isasymand}\ \isaconst{sri{\isacharunderscore}{\kern0pt}host{\isachardot}{\kern0pt}sri{\isacharunderscore}{\kern0pt}gdh}\ \isavar{slt}\ \isavar{sR}\ \isavar{E}\ \isavar{ar}\ \isavar{lv}\ \isavar{rz}\ \isavar{{\isasymbeta}}\ \isavar{w}\isasep\isanewline
}%
\SNIP{SIGA-Paper-Statements:thm:sri-gd-down+1-2}{%
{\isasymlbrakk}\isaconst{sri{\isacharunderscore}{\kern0pt}hostv}\ \isavar{slt}\ \isavar{sR}\ \isavar{E}\ \isavar{ar}\ \isavar{lv}\ \isavar{ante}\ \isavar{X}{\isacharsemicolon}{\kern0pt}\ {\isasymAnd}\isabound{j}{\isachardot}{\kern0pt}\ \isavar{lv}\ \isabound{j}\ {\isasymle}\ \isavar{rz}\ {\isasymLongrightarrow}\ \isavar{Kp}\ \isabound{j}{\isacharsemicolon}{\kern0pt}\ {\isasymAnd}\isabound{k}\ \isabound{ns}{\isachardot}{\kern0pt}\ {\isasymlbrakk}\isabound{k}\ {\isasymin}\ \isavar{E}{\isacharsemicolon}{\kern0pt}\ \isaconst{length}\ \isabound{ns}\ {\isacharequal}{\kern0pt}\ \isavar{ar}\ \isabound{k}{\isacharsemicolon}{\kern0pt}\ \isaconst{sri{\isacharunderscore}{\kern0pt}host{\isachardot}{\kern0pt}sri{\isacharunderscore}{\kern0pt}lowN}\ \isavar{slt}\ \isavar{ar}\ \isavar{lv}\ \isavar{rz}\ \isavar{{\isasymbeta}}\ \isabound{k}\ \isabound{ns}{\isacharsemicolon}{\kern0pt}\ \isavar{Llow}\ {\isacharparenleft}{\kern0pt}\isavar{lv}\ \isabound{k}{\isacharparenright}{\kern0pt}\ {\isacharparenleft}{\kern0pt}\isavar{ante}\ \isabound{k}\ {\isacharparenleft}{\kern0pt}\isaconst{map}\ \isaconst{trm{\isacharunderscore}{\kern0pt}num}\ \isabound{ns}{\isacharparenright}{\kern0pt}{\isacharparenright}{\kern0pt}{\isasymrbrakk}\ {\isasymLongrightarrow}\ \isavar{Ltop}\ {\isacharparenleft}{\kern0pt}\isavar{lv}\ \isabound{k}{\isacharparenright}{\kern0pt}\ {\isacharparenleft}{\kern0pt}\isavar{ante}\ \isabound{k}\ {\isacharparenleft}{\kern0pt}\isaconst{map}\ \isaconst{trm{\isacharunderscore}{\kern0pt}num}\ \isabound{ns}{\isacharparenright}{\kern0pt}{\isacharparenright}{\kern0pt}{\isacharsemicolon}{\kern0pt}\ \isaconst{sri{\isacharunderscore}{\kern0pt}host{\isachardot}{\kern0pt}rko}\ \isavar{E}\ \isavar{ar}\ \isavar{lv}\ \isavar{ante}\ \isavar{X}\ \isavar{bnd}\ \isavar{Ltop}\ {\isacharparenleft}{\kern0pt}{\isasymlambda}{\isacharunderscore}{\kern0pt}{\isachardot}{\kern0pt}\ \isaconst{True}{\isacharparenright}{\kern0pt}\ \isavar{s}\ \isavar{t}\ \isavar{r}{\isasymrbrakk}\ {\isasymLongrightarrow}\ \isaconst{sri{\isacharunderscore}{\kern0pt}gd}\ \isavar{slt}\ \isavar{sR}\ \isavar{E}\ \isavar{lv}\ \isavar{ar}\ \isavar{rz}\ \isavar{{\isasymbeta}}\ {\isacharbraceleft}{\kern0pt}{\isacharbraceright}{\kern0pt}\ {\isacharbraceleft}{\kern0pt}{\isacharbraceright}{\kern0pt}\ \isavar{t}\ {\isasymlongrightarrow}\ {\isacharparenleft}{\kern0pt}{\isasymexists}\isabound{s{\isacharprime}{\kern0pt}}{\isachardot}{\kern0pt}\ \isaconst{sri{\isacharunderscore}{\kern0pt}host{\isachardot}{\kern0pt}rko}\ \isavar{E}\ \isavar{ar}\ \isavar{lv}\ \isavar{ante}\ \isavar{X}\ \isavar{bnd}\ \isavar{Llow}\ \isavar{Kp}\ \isabound{s{\isacharprime}{\kern0pt}}\ \isavar{t}\ \isavar{r}{\isacharparenright}{\kern0pt}}%
}%
\SNIP{SIGA-Paper-Statements:thm:sri-level-down+1-0}{%
\isakeywordONE{thm}\isamarkupfalse%
\ sri{\isacharunderscore}{\kern0pt}level{\isacharunderscore}{\kern0pt}down%
\isanewline%
}%
\SNIP{SIGA-Paper-Statements:thm:sri-level-down+1-1}{%
\isa{{\isasymlbrakk}\isaconst{sri{\isacharunderscore}{\kern0pt}hostv}\ \isavar{slt}\ \isavar{sR}\ \isavar{E}\ \isavar{ar}\ \isavar{lv}\ \isavar{ante}\ \isavar{X}{\isacharsemicolon}{\kern0pt}\ \isaconst{sri{\isacharunderscore}{\kern0pt}ok}\ \isavar{E}\ {\isacharparenleft}{\kern0pt}{\isasymlambda}\isabound{j}{\isachardot}{\kern0pt}\ \isavar{lv}\ \isabound{j}\ {\isacharless}{\kern0pt}\ \isavar{l}{\isacharparenright}{\kern0pt}\ \isavar{{\isasymphi}}{\isacharsemicolon}{\kern0pt}\ \isaconst{sri{\isacharunderscore}{\kern0pt}host{\isachardot}{\kern0pt}rko}\ \isavar{E}\ \isavar{ar}\ \isavar{lv}\ \isavar{ante}\ \isavar{X}\ \isavar{bnd}\ {\isacharparenleft}{\kern0pt}\isaconst{sri{\isacharunderscore}{\kern0pt}host{\isachardot}{\kern0pt}sri{\isacharunderscore}{\kern0pt}L}\ \isavar{slt}\ \isavar{E}\ \isavar{ar}\ \isavar{lv}\ \isavar{ante}\ \isavar{X}\ \isavar{bnd}{\isacharparenright}{\kern0pt}\ {\isacharparenleft}{\kern0pt}{\isasymlambda}{\isacharunderscore}{\kern0pt}{\isachardot}{\kern0pt}\ \isaconst{True}{\isacharparenright}{\kern0pt}\ \isavar{s}\ \isavar{{\isasymphi}}\ {\isasymlbrace}\isaconst{True}{\isasymrbrace}{\isasymrbrakk}\ {\isasymLongrightarrow}\ \isaconst{sri{\isacharunderscore}{\kern0pt}host{\isachardot}{\kern0pt}sri{\isacharunderscore}{\kern0pt}L}\ \isavar{slt}\ \isavar{E}\ \isavar{ar}\ \isavar{lv}\ \isavar{ante}\ \isavar{X}\ \isavar{bnd}\ \isavar{l}\ \isavar{{\isasymphi}}}%
}%
\SNIP{SIGA-Paper-Statements:thm:sri-acc-conj+1-0}{%
\isakeywordONE{thm}\isamarkupfalse%
\ sri{\isacharunderscore}{\kern0pt}acc{\isacharunderscore}{\kern0pt}conj%
\isanewline%
}%
\SNIP{SIGA-Paper-Statements:thm:sri-acc-conj+1-1}{%
\isa{{\isasymlbrakk}\isaconst{sri{\isacharunderscore}{\kern0pt}hostv}\ \isavar{slt}\ \isavar{sR}\ \isavar{E}\ \isavar{ar}\ \isavar{lv}\ \isavar{ante}\ \isavar{X}{\isacharsemicolon}{\kern0pt}\ \isaconst{sri{\isacharunderscore}{\kern0pt}host{\isachardot}{\kern0pt}rko}\ \isavar{E}\ \isavar{ar}\ \isavar{lv}\ \isavar{ante}\ \isavar{X}\ \isavar{bnd}\ \isavar{L}\ \isavar{Kp}\ \isavar{s}\ {\isacharparenleft}{\kern0pt}\isaconst{sri{\isacharunderscore}{\kern0pt}acc}\ {\isacharparenleft}{\kern0pt}\isavar{sR}\ \isavar{r}{\isacharparenright}{\kern0pt}\ \isactrlbold {\isasymcdot}\ {\isacharparenleft}{\kern0pt}\isactrlbold n\isavar{b}{\isacharparenright}{\kern0pt}\ \isactrlbold {\isasymand}\ \isavar{{\isasympsi}}{\isacharparenright}{\kern0pt}\ {\isasymlbrace}\isaconst{True}{\isasymrbrace}{\isasymrbrakk}\ {\isasymLongrightarrow}\ \isavar{b}\ {\isasymin}\ \isaconst{sri{\isacharunderscore}{\kern0pt}ord{\isachardot}{\kern0pt}sri{\isacharunderscore}{\kern0pt}accs}\ \isavar{slt}\ \isavar{r}}%
}%
\SNIP{SIGA-Paper-Statements:context:sri-host+8-0}{%
\isakeywordONE{context}\isamarkupfalse%
\ sri{\isacharunderscore}{\kern0pt}host%
}%
\SNIP{SIGA-Paper-Statements:thm:sri-lvl-up+1-0}{%
\isakeywordONE{thm}\isamarkupfalse%
\ sri{\isacharunderscore}{\kern0pt}lvl{\isacharunderscore}{\kern0pt}up%
\isanewline%
}%
\SNIP{SIGA-Paper-Statements:thm:sri-lvl-up+1-1}{%
\isa{{\isasymlbrakk}\isaconst{sri{\isacharunderscore}{\kern0pt}host}\ \isavar{slt}\ \isavar{sR}\ \isavar{E}\ \isavar{ar}\ \isavar{lv}\ \isavar{ante}\ \isavar{X}{\isacharsemicolon}{\kern0pt}\ \isaconst{sri{\isacharunderscore}{\kern0pt}host{\isachardot}{\kern0pt}sri{\isacharunderscore}{\kern0pt}L}\ \isavar{slt}\ \isavar{E}\ \isavar{ar}\ \isavar{lv}\ \isavar{ante}\ \isavar{X}\ \isavar{bnd}\ {\isacharparenleft}{\kern0pt}\isavar{lv}\ \isavar{k}{\isacharparenright}{\kern0pt}\ \isavar{{\isasymphi}}{\isasymrbrakk}\ {\isasymLongrightarrow}\ {\isasymexists}\isabound{s}{\isachardot}{\kern0pt}\ \isaconst{sri{\isacharunderscore}{\kern0pt}host{\isachardot}{\kern0pt}rko}\ \isavar{E}\ \isavar{ar}\ \isavar{lv}\ \isavar{ante}\ \isavar{X}\ \isavar{bnd}\ {\isacharparenleft}{\kern0pt}\isaconst{sri{\isacharunderscore}{\kern0pt}host{\isachardot}{\kern0pt}sri{\isacharunderscore}{\kern0pt}L}\ \isavar{slt}\ \isavar{E}\ \isavar{ar}\ \isavar{lv}\ \isavar{ante}\ \isavar{X}\ \isavar{bnd}{\isacharparenright}{\kern0pt}\ {\isacharparenleft}{\kern0pt}{\isasymlambda}{\isacharunderscore}{\kern0pt}{\isachardot}{\kern0pt}\ \isaconst{True}{\isacharparenright}{\kern0pt}\ \isabound{s}\ \isavar{{\isasymphi}}\ {\isasymlbrace}\isaconst{True}{\isasymrbrace}}%
}%
\SNIP{SIGA-Paper-Statements:thm:sri-entails-sub0+1-0}{%
\isakeywordONE{thm}\isamarkupfalse%
\ sri{\isacharunderscore}{\kern0pt}entails{\isacharunderscore}{\kern0pt}sub{\isadigit{0}}%
\isanewline%
}%
\SNIP{SIGA-Paper-Statements:thm:sri-entails-sub0+1-1}{%
\isa{{\isasymlbrakk}\isaconst{sri{\isacharunderscore}{\kern0pt}host}\ \isavar{slt}\ \isavar{sR}\ \isavar{E}\ \isavar{ar}\ \isavar{lv}\ \isavar{ante}\ \isavar{X}{\isacharsemicolon}{\kern0pt}\ \isaconst{prf{\isacharunderscore}{\kern0pt}derives{\isachardot}{\kern0pt}entails}\ {\isacharparenleft}{\kern0pt}\isaconst{sri{\isacharunderscore}{\kern0pt}host{\isachardot}{\kern0pt}sri{\isacharunderscore}{\kern0pt}derives}\ \isavar{E}\ \isavar{ar}\ \isavar{ante}\ \isavar{X}\ \isavar{b}{\isacharparenright}{\kern0pt}\ \isavar{{\isasymGamma}}\ \isavar{c}{\isasymrbrakk}\ {\isasymLongrightarrow}\ \isaconst{prf{\isacharunderscore}{\kern0pt}derives{\isachardot}{\kern0pt}entails}\ {\isacharparenleft}{\kern0pt}\isaconst{sri{\isacharunderscore}{\kern0pt}host{\isachardot}{\kern0pt}sri{\isacharunderscore}{\kern0pt}derives}\ \isavar{E}\ \isavar{ar}\ \isavar{ante}\ \isavar{X}\ {\isacharparenleft}{\kern0pt}{\isasymlambda}{\isacharunderscore}{\kern0pt}\ {\isacharunderscore}{\kern0pt}{\isachardot}{\kern0pt}\ {\isacharbrackleft}{\kern0pt}{\isacharbrackright}{\kern0pt}{\isacharparenright}{\kern0pt}{\isacharparenright}{\kern0pt}\ \isavar{{\isasymGamma}}\ \isavar{c}}%
}%
\SNIP{SIGA-Paper-Statements:thm:sgsi-A1-at1+1-0}{%
\isakeywordONE{thm}\isamarkupfalse%
\ sgsi{\isacharunderscore}{\kern0pt}A{\isadigit{1}}{\isacharunderscore}{\kern0pt}at{\isadigit{1}}%
\isanewline%
}%
\SNIP{SIGA-Paper-Statements:thm:sgsi-A1-at1+1-1}{%
\isa{{\isasymlbrakk}\isaconst{sri{\isacharunderscore}{\kern0pt}host}\ \isavar{slt}\ \isavar{sR}\ \isavar{E}\ \isavar{ar}\ \isavar{lv}\ \isavar{ante}\ \isavar{X}{\isacharsemicolon}{\kern0pt}\ \isaconst{wfcW}\ {\isacharparenleft}{\kern0pt}\isaconst{wftx}\ \isavar{E}{\isacharparenright}{\kern0pt}\ \isavar{{\isasymDelta}}{\isacharsemicolon}{\kern0pt}\ \isaconst{prf{\isacharunderscore}{\kern0pt}derives{\isachardot}{\kern0pt}entails}\ {\isacharparenleft}{\kern0pt}\isaconst{sri{\isacharunderscore}{\kern0pt}host{\isachardot}{\kern0pt}sri{\isacharunderscore}{\kern0pt}derives}\ \isavar{E}\ \isavar{ar}\ \isavar{ante}\ \isavar{X}\ \isavar{bnd}{\isacharparenright}{\kern0pt}\ \isavar{{\isasymDelta}}\ {\isacharparenleft}{\kern0pt}\isavar{x}\ \isactrlbold N{\isacharparenright}{\kern0pt}{\isacharsemicolon}{\kern0pt}\ \isaconst{prf{\isacharunderscore}{\kern0pt}derives{\isachardot}{\kern0pt}entails}\ {\isacharparenleft}{\kern0pt}\isaconst{sri{\isacharunderscore}{\kern0pt}host{\isachardot}{\kern0pt}sri{\isacharunderscore}{\kern0pt}derives}\ \isavar{E}\ \isavar{ar}\ \isavar{ante}\ \isavar{X}\ \isavar{bnd}{\isacharparenright}{\kern0pt}\ \isavar{{\isasymDelta}}\ {\isacharparenleft}{\kern0pt}\isavar{x}\ \isactrlbold {\isacharequal}{\kern0pt}\ \isactrlbold n{\isadigit{1}}{\isacharparenright}{\kern0pt}{\isasymrbrakk}\ {\isasymLongrightarrow}\ \isaconst{prf{\isacharunderscore}{\kern0pt}derives{\isachardot}{\kern0pt}entails}\ {\isacharparenleft}{\kern0pt}\isaconst{sri{\isacharunderscore}{\kern0pt}host{\isachardot}{\kern0pt}sri{\isacharunderscore}{\kern0pt}derives}\ \isavar{E}\ \isavar{ar}\ \isavar{ante}\ \isavar{X}\ \isavar{bnd}{\isacharparenright}{\kern0pt}\ \isavar{{\isasymDelta}}\ {\isacharparenleft}{\kern0pt}\isaconst{sgsi{\isacharunderscore}{\kern0pt}anteS}\ \isaconst{sgsi{\isacharunderscore}{\kern0pt}S}\ \isavar{x}{\isacharparenright}{\kern0pt}}%
}%
\SNIP{SIGA-Paper-Statements:thm:sgsi-closure+1-0}{%
\isakeywordONE{thm}\isamarkupfalse%
\ sgsi{\isacharunderscore}{\kern0pt}closure%
\isanewline%
}%
\SNIP{SIGA-Paper-Statements:thm:sgsi-closure+1-1}{%
\isa{\isaconst{sri{\isacharunderscore}{\kern0pt}host}\ \isavar{slt}\ \isavar{sR}\ \isavar{E}\ \isavar{ar}\ \isavar{lv}\ \isavar{ante}\ \isavar{X}\ {\isasymLongrightarrow}\ \isaconst{prf{\isacharunderscore}{\kern0pt}derives{\isachardot}{\kern0pt}entails}\ {\isacharparenleft}{\kern0pt}\isaconst{sri{\isacharunderscore}{\kern0pt}host{\isachardot}{\kern0pt}sri{\isacharunderscore}{\kern0pt}derives}\ \isavar{E}\ \isavar{ar}\ \isavar{ante}\ \isavar{X}\ \isavar{bnd}{\isacharparenright}{\kern0pt}\ {\isacharparenleft}{\kern0pt}\isaconst{trmVar}\ \isavar{i}\ \isactrlbold N\ {\isasymtriangleright}\ \isactrlbold {\isasymnot}\isaconst{sgsi{\isacharunderscore}{\kern0pt}anteS}\ \isaconst{sgsi{\isacharunderscore}{\kern0pt}S}\ {\isacharparenleft}{\kern0pt}\isaconst{trmVar}\ \isavar{i}{\isacharparenright}{\kern0pt}\ {\isasymtriangleright}\ {\isasymemptyset}{\isacharparenright}{\kern0pt}\ {\isacharparenleft}{\kern0pt}\isaconst{bsub}\ {\isacharparenleft}{\kern0pt}\isaconst{trmVar}\ \isavar{i}{\isacharparenright}{\kern0pt}\ \isaconst{sgsi{\isacharunderscore}{\kern0pt}S}{\isacharparenright}{\kern0pt}}%
}%
\SNIP{SIGA-Paper-Statements:thm:sgsi-A0-at0+1-0}{%
\isakeywordONE{thm}\isamarkupfalse%
\ sgsi{\isacharunderscore}{\kern0pt}A{\isadigit{0}}{\isacharunderscore}{\kern0pt}at{\isadigit{0}}%
\isanewline%
}%
\SNIP{SIGA-Paper-Statements:thm:sgsi-A0-at0+1-1}{%
\isa{{\isasymlbrakk}\isaconst{sri{\isacharunderscore}{\kern0pt}host}\ \isavar{slt}\ \isavar{sR}\ \isavar{E}\ \isavar{ar}\ \isavar{lv}\ \isavar{ante}\ \isavar{X}{\isacharsemicolon}{\kern0pt}\ \isaconst{wfcW}\ {\isacharparenleft}{\kern0pt}\isaconst{wftx}\ \isavar{E}{\isacharparenright}{\kern0pt}\ \isavar{{\isasymDelta}}{\isacharsemicolon}{\kern0pt}\ \isaconst{prf{\isacharunderscore}{\kern0pt}derives{\isachardot}{\kern0pt}entails}\ {\isacharparenleft}{\kern0pt}\isaconst{sri{\isacharunderscore}{\kern0pt}host{\isachardot}{\kern0pt}sri{\isacharunderscore}{\kern0pt}derives}\ \isavar{E}\ \isavar{ar}\ \isavar{ante}\ \isavar{X}\ \isavar{bnd}{\isacharparenright}{\kern0pt}\ \isavar{{\isasymDelta}}\ {\isacharparenleft}{\kern0pt}\isavar{x}\ \isactrlbold N{\isacharparenright}{\kern0pt}{\isacharsemicolon}{\kern0pt}\ \isaconst{prf{\isacharunderscore}{\kern0pt}derives{\isachardot}{\kern0pt}entails}\ {\isacharparenleft}{\kern0pt}\isaconst{sri{\isacharunderscore}{\kern0pt}host{\isachardot}{\kern0pt}sri{\isacharunderscore}{\kern0pt}derives}\ \isavar{E}\ \isavar{ar}\ \isavar{ante}\ \isavar{X}\ \isavar{bnd}{\isacharparenright}{\kern0pt}\ \isavar{{\isasymDelta}}\ {\isacharparenleft}{\kern0pt}\isavar{x}\ \isactrlbold {\isacharequal}{\kern0pt}\ \isactrlbold {\isadigit{0}}{\isacharparenright}{\kern0pt}{\isasymrbrakk}\ {\isasymLongrightarrow}\ \isaconst{prf{\isacharunderscore}{\kern0pt}derives{\isachardot}{\kern0pt}entails}\ {\isacharparenleft}{\kern0pt}\isaconst{sri{\isacharunderscore}{\kern0pt}host{\isachardot}{\kern0pt}sri{\isacharunderscore}{\kern0pt}derives}\ \isavar{E}\ \isavar{ar}\ \isavar{ante}\ \isavar{X}\ \isavar{bnd}{\isacharparenright}{\kern0pt}\ \isavar{{\isasymDelta}}\ {\isacharparenleft}{\kern0pt}\isaconst{sgsi{\isacharunderscore}{\kern0pt}anteS}\ \isaconst{sgsi{\isacharunderscore}{\kern0pt}S{\isadigit{0}}}\ \isavar{x}{\isacharparenright}{\kern0pt}}%
}%
\SNIP{SIGA-Paper-Statements:thm:sgsi-closure0+1-0}{%
\isakeywordONE{thm}\isamarkupfalse%
\ sgsi{\isacharunderscore}{\kern0pt}closure{\isadigit{0}}%
\isanewline%
}%
\SNIP{SIGA-Paper-Statements:thm:sgsi-closure0+1-1}{%
\isa{\isaconst{sri{\isacharunderscore}{\kern0pt}host}\ \isavar{slt}\ \isavar{sR}\ \isavar{E}\ \isavar{ar}\ \isavar{lv}\ \isavar{ante}\ \isavar{X}\ {\isasymLongrightarrow}\ \isaconst{prf{\isacharunderscore}{\kern0pt}derives{\isachardot}{\kern0pt}entails}\ {\isacharparenleft}{\kern0pt}\isaconst{sri{\isacharunderscore}{\kern0pt}host{\isachardot}{\kern0pt}sri{\isacharunderscore}{\kern0pt}derives}\ \isavar{E}\ \isavar{ar}\ \isavar{ante}\ \isavar{X}\ \isavar{bnd}{\isacharparenright}{\kern0pt}\ {\isacharparenleft}{\kern0pt}\isaconst{trmVar}\ \isavar{i}\ \isactrlbold N\ {\isasymtriangleright}\ \isactrlbold {\isasymnot}\isaconst{sgsi{\isacharunderscore}{\kern0pt}anteS}\ \isaconst{sgsi{\isacharunderscore}{\kern0pt}S{\isadigit{0}}}\ {\isacharparenleft}{\kern0pt}\isaconst{trmVar}\ \isavar{i}{\isacharparenright}{\kern0pt}\ {\isasymtriangleright}\ {\isasymemptyset}{\isacharparenright}{\kern0pt}\ {\isacharparenleft}{\kern0pt}\isaconst{bsub}\ {\isacharparenleft}{\kern0pt}\isaconst{trmVar}\ \isavar{i}{\isacharparenright}{\kern0pt}\ \isaconst{sgsi{\isacharunderscore}{\kern0pt}S{\isadigit{0}}}{\isacharparenright}{\kern0pt}}%
}%
\SNIP{SIGA-Paper-Statements:context:sgf-ex+3-0}{%
\isakeywordONE{context}\isamarkupfalse%
\ sgf{\isacharunderscore}{\kern0pt}ex%
}%
\SNIP{SIGA-Paper-Statements:thm:sgf-acc-ir-gfix+1-0}{%
\isakeywordONE{thm}\isamarkupfalse%
\ sgf{\isacharunderscore}{\kern0pt}acc{\isacharunderscore}{\kern0pt}ir{\isacharunderscore}{\kern0pt}gfix%
\isanewline%
}%
\SNIP{SIGA-Paper-Statements:thm:sgf-acc-ir-gfix+1-1}{%
\isa{{\isasymlbrakk}\isaconst{sgf{\isacharunderscore}{\kern0pt}ex}\ \isavar{slt}\ \isavar{sR}\ \isavar{E}\ \isavar{ar}\ \isavar{lv}\ \isavar{ante}\ \isavar{k{\isadigit{0}}{\isachardot}{\kern0pt}{\isadigit{0}}}{\isacharsemicolon}{\kern0pt}\ \isaconst{prf{\isacharunderscore}{\kern0pt}derives{\isachardot}{\kern0pt}entails}\ {\isacharparenleft}{\kern0pt}\isaconst{sri{\isacharunderscore}{\kern0pt}host{\isachardot}{\kern0pt}sri{\isacharunderscore}{\kern0pt}derives}\ \isavar{E}\ \isavar{ar}\ \isavar{ante}\ {\isacharparenleft}{\kern0pt}\isaconst{sri{\isacharunderscore}{\kern0pt}tab{\isachardot}{\kern0pt}sgf{\isacharunderscore}{\kern0pt}gfix}\ \isavar{E}\ \isavar{ar}{\isacharparenright}{\kern0pt}\ {\isacharparenleft}{\kern0pt}{\isasymlambda}{\isacharunderscore}{\kern0pt}\ {\isacharunderscore}{\kern0pt}{\isachardot}{\kern0pt}\ {\isacharbrackleft}{\kern0pt}{\isacharbrackright}{\kern0pt}{\isacharparenright}{\kern0pt}{\isacharparenright}{\kern0pt}\ \isavar{{\isasymGamma}}\ {\isacharparenleft}{\kern0pt}\isaconst{sgf{\isacharunderscore}{\kern0pt}Gfix}\ {\isacharparenleft}{\kern0pt}\isaconst{sgf{\isacharunderscore}{\kern0pt}ex{\isachardot}{\kern0pt}sgf{\isacharunderscore}{\kern0pt}accPhi}\ \isavar{k{\isadigit{0}}{\isachardot}{\kern0pt}{\isadigit{0}}}{\isacharparenright}{\kern0pt}\ \isactrlbold {\isasymcdot}\ \isavar{x}{\isacharparenright}{\kern0pt}{\isacharsemicolon}{\kern0pt}\ \isaconst{prf{\isacharunderscore}{\kern0pt}derives{\isachardot}{\kern0pt}entails}\ {\isacharparenleft}{\kern0pt}\isaconst{sri{\isacharunderscore}{\kern0pt}host{\isachardot}{\kern0pt}sri{\isacharunderscore}{\kern0pt}derives}\ \isavar{E}\ \isavar{ar}\ \isavar{ante}\ {\isacharparenleft}{\kern0pt}\isaconst{sri{\isacharunderscore}{\kern0pt}tab{\isachardot}{\kern0pt}sgf{\isacharunderscore}{\kern0pt}gfix}\ \isavar{E}\ \isavar{ar}{\isacharparenright}{\kern0pt}\ {\isacharparenleft}{\kern0pt}{\isasymlambda}{\isacharunderscore}{\kern0pt}\ {\isacharunderscore}{\kern0pt}{\isachardot}{\kern0pt}\ {\isacharbrackleft}{\kern0pt}{\isacharbrackright}{\kern0pt}{\isacharparenright}{\kern0pt}{\isacharparenright}{\kern0pt}\ {\isacharparenleft}{\kern0pt}\isaconst{trmVar}\ \isavar{i}\ \isactrlbold N\ {\isasymtriangleright}\ \isaconst{bsub}\ {\isacharparenleft}{\kern0pt}\isaconst{trmVar}\ \isavar{i}{\isacharparenright}{\kern0pt}\ {\isacharparenleft}{\kern0pt}\isaconst{sgf{\isacharunderscore}{\kern0pt}asub}\ {\isacharparenleft}{\kern0pt}\isactrlbold {\isasymlambda}\isavar{c}{\isacharparenright}{\kern0pt}\ {\isacharparenleft}{\kern0pt}\isaconst{sgf{\isacharunderscore}{\kern0pt}ex{\isachardot}{\kern0pt}sgf{\isacharunderscore}{\kern0pt}accPhi}\ \isavar{k{\isadigit{0}}{\isachardot}{\kern0pt}{\isadigit{0}}}{\isacharparenright}{\kern0pt}{\isacharparenright}{\kern0pt}\ {\isasymtriangleright}\ \isavar{{\isasymGamma}}{\isacharparenright}{\kern0pt}\ {\isacharparenleft}{\kern0pt}\isaconst{bsub}\ {\isacharparenleft}{\kern0pt}\isaconst{trmVar}\ \isavar{i}{\isacharparenright}{\kern0pt}\ \isavar{c}{\isacharparenright}{\kern0pt}{\isacharsemicolon}{\kern0pt}\ \isaconst{prf{\isacharunderscore}{\kern0pt}derives{\isachardot}{\kern0pt}entails}\ {\isacharparenleft}{\kern0pt}\isaconst{sri{\isacharunderscore}{\kern0pt}host{\isachardot}{\kern0pt}sri{\isacharunderscore}{\kern0pt}derives}\ \isavar{E}\ \isavar{ar}\ \isavar{ante}\ {\isacharparenleft}{\kern0pt}\isaconst{sri{\isacharunderscore}{\kern0pt}tab{\isachardot}{\kern0pt}sgf{\isacharunderscore}{\kern0pt}gfix}\ \isavar{E}\ \isavar{ar}{\isacharparenright}{\kern0pt}\ {\isacharparenleft}{\kern0pt}{\isasymlambda}{\isacharunderscore}{\kern0pt}\ {\isacharunderscore}{\kern0pt}{\isachardot}{\kern0pt}\ {\isacharbrackleft}{\kern0pt}{\isacharbrackright}{\kern0pt}{\isacharparenright}{\kern0pt}{\isacharparenright}{\kern0pt}\ \isavar{{\isasymGamma}}\ {\isacharparenleft}{\kern0pt}\isavar{x}\ \isactrlbold N{\isacharparenright}{\kern0pt}{\isacharsemicolon}{\kern0pt}\ \isaconst{wftx}\ \isavar{E}\ \isavar{c}{\isacharsemicolon}{\kern0pt}\ {\isasymnot}\ \isaconst{free}\ \isavar{i}\ \isavar{{\isasymGamma}}{\isacharsemicolon}{\kern0pt}\ {\isasymnot}\ \isaconst{free}\ \isavar{i}\ {\isacharparenleft}{\kern0pt}\isactrlbold {\isasymlambda}\isavar{c}{\isacharparenright}{\kern0pt}{\isasymrbrakk}\ {\isasymLongrightarrow}\ \isaconst{prf{\isacharunderscore}{\kern0pt}derives{\isachardot}{\kern0pt}entails}\ {\isacharparenleft}{\kern0pt}\isaconst{sri{\isacharunderscore}{\kern0pt}host{\isachardot}{\kern0pt}sri{\isacharunderscore}{\kern0pt}derives}\ \isavar{E}\ \isavar{ar}\ \isavar{ante}\ {\isacharparenleft}{\kern0pt}\isaconst{sri{\isacharunderscore}{\kern0pt}tab{\isachardot}{\kern0pt}sgf{\isacharunderscore}{\kern0pt}gfix}\ \isavar{E}\ \isavar{ar}{\isacharparenright}{\kern0pt}\ {\isacharparenleft}{\kern0pt}{\isasymlambda}{\isacharunderscore}{\kern0pt}\ {\isacharunderscore}{\kern0pt}{\isachardot}{\kern0pt}\ {\isacharbrackleft}{\kern0pt}{\isacharbrackright}{\kern0pt}{\isacharparenright}{\kern0pt}{\isacharparenright}{\kern0pt}\ \isavar{{\isasymGamma}}\ {\isacharparenleft}{\kern0pt}\isaconst{bsub}\ \isavar{x}\ \isavar{c}{\isacharparenright}{\kern0pt}}%
}%
\SNIP{SIGA-Paper-Statements:thm:sgf-acc-W-intro+1-0}{%
\isakeywordONE{thm}\isamarkupfalse%
\ sgf{\isacharunderscore}{\kern0pt}acc{\isacharunderscore}{\kern0pt}W{\isacharunderscore}{\kern0pt}intro%
\isanewline%
}%
\SNIP{SIGA-Paper-Statements:thm:sgf-acc-W-intro+1-1}{%
\isa{{\isasymlbrakk}\isaconst{sgf{\isacharunderscore}{\kern0pt}ex}\ \isavar{slt}\ \isavar{sR}\ \isavar{E}\ \isavar{ar}\ \isavar{lv}\ \isavar{ante}\ \isavar{k{\isadigit{0}}{\isachardot}{\kern0pt}{\isadigit{0}}}{\isacharsemicolon}{\kern0pt}\ \isaconst{prf{\isacharunderscore}{\kern0pt}derives{\isachardot}{\kern0pt}entails}\ {\isacharparenleft}{\kern0pt}\isaconst{sri{\isacharunderscore}{\kern0pt}host{\isachardot}{\kern0pt}sri{\isacharunderscore}{\kern0pt}derives}\ \isavar{E}\ \isavar{ar}\ \isavar{ante}\ {\isacharparenleft}{\kern0pt}\isaconst{sri{\isacharunderscore}{\kern0pt}tab{\isachardot}{\kern0pt}sgf{\isacharunderscore}{\kern0pt}gfix}\ \isavar{E}\ \isavar{ar}{\isacharparenright}{\kern0pt}\ {\isacharparenleft}{\kern0pt}{\isasymlambda}{\isacharunderscore}{\kern0pt}\ {\isacharunderscore}{\kern0pt}{\isachardot}{\kern0pt}\ {\isacharbrackleft}{\kern0pt}{\isacharbrackright}{\kern0pt}{\isacharparenright}{\kern0pt}{\isacharparenright}{\kern0pt}\ \isavar{{\isasymGamma}}\ {\isacharparenleft}{\kern0pt}\isavar{a}\ \isactrlbold N{\isacharparenright}{\kern0pt}{\isacharsemicolon}{\kern0pt}\ \isaconst{wfcW}\ {\isacharparenleft}{\kern0pt}\isaconst{wftx}\ \isavar{E}{\isacharparenright}{\kern0pt}\ \isavar{{\isasymGamma}}{\isacharsemicolon}{\kern0pt}\ {\isasymAnd}\isabound{i}{\isachardot}{\kern0pt}\ {\isasymnot}\ \isaconst{free}\ \isabound{i}\ \isavar{{\isasymGamma}}\ {\isasymLongrightarrow}\ \isaconst{prf{\isacharunderscore}{\kern0pt}derives{\isachardot}{\kern0pt}entails}\ {\isacharparenleft}{\kern0pt}\isaconst{sri{\isacharunderscore}{\kern0pt}host{\isachardot}{\kern0pt}sri{\isacharunderscore}{\kern0pt}derives}\ \isavar{E}\ \isavar{ar}\ \isavar{ante}\ {\isacharparenleft}{\kern0pt}\isaconst{sri{\isacharunderscore}{\kern0pt}tab{\isachardot}{\kern0pt}sgf{\isacharunderscore}{\kern0pt}gfix}\ \isavar{E}\ \isavar{ar}{\isacharparenright}{\kern0pt}\ {\isacharparenleft}{\kern0pt}{\isasymlambda}{\isacharunderscore}{\kern0pt}\ {\isacharunderscore}{\kern0pt}{\isachardot}{\kern0pt}\ {\isacharbrackleft}{\kern0pt}{\isacharbrackright}{\kern0pt}{\isacharparenright}{\kern0pt}{\isacharparenright}{\kern0pt}\ {\isacharparenleft}{\kern0pt}\isavar{ante}\ \isavar{k{\isadigit{0}}{\isachardot}{\kern0pt}{\isadigit{0}}}\ {\isacharbrackleft}{\kern0pt}\isavar{a}{\isacharcomma}{\kern0pt}\ \isaconst{trmVar}\ \isabound{i}{\isacharbrackright}{\kern0pt}\ {\isasymtriangleright}\ \isaconst{trmVar}\ \isabound{i}\ \isactrlbold N\ {\isasymtriangleright}\ \isavar{{\isasymGamma}}{\isacharparenright}{\kern0pt}\ {\isacharparenleft}{\kern0pt}\isaconst{sgf{\isacharunderscore}{\kern0pt}Gfix}\ {\isacharparenleft}{\kern0pt}\isaconst{sgf{\isacharunderscore}{\kern0pt}ex{\isachardot}{\kern0pt}sgf{\isacharunderscore}{\kern0pt}accPhi}\ \isavar{k{\isadigit{0}}{\isachardot}{\kern0pt}{\isadigit{0}}}{\isacharparenright}{\kern0pt}\ \isactrlbold {\isasymcdot}\ \isaconst{trmVar}\ \isabound{i}{\isacharparenright}{\kern0pt}{\isasymrbrakk}\ {\isasymLongrightarrow}\ \isaconst{prf{\isacharunderscore}{\kern0pt}derives{\isachardot}{\kern0pt}entails}\ {\isacharparenleft}{\kern0pt}\isaconst{sri{\isacharunderscore}{\kern0pt}host{\isachardot}{\kern0pt}sri{\isacharunderscore}{\kern0pt}derives}\ \isavar{E}\ \isavar{ar}\ \isavar{ante}\ {\isacharparenleft}{\kern0pt}\isaconst{sri{\isacharunderscore}{\kern0pt}tab{\isachardot}{\kern0pt}sgf{\isacharunderscore}{\kern0pt}gfix}\ \isavar{E}\ \isavar{ar}{\isacharparenright}{\kern0pt}\ {\isacharparenleft}{\kern0pt}{\isasymlambda}{\isacharunderscore}{\kern0pt}\ {\isacharunderscore}{\kern0pt}{\isachardot}{\kern0pt}\ {\isacharbrackleft}{\kern0pt}{\isacharbrackright}{\kern0pt}{\isacharparenright}{\kern0pt}{\isacharparenright}{\kern0pt}\ \isavar{{\isasymGamma}}\ {\isacharparenleft}{\kern0pt}\isaconst{sgf{\isacharunderscore}{\kern0pt}Gfix}\ {\isacharparenleft}{\kern0pt}\isaconst{sgf{\isacharunderscore}{\kern0pt}ex{\isachardot}{\kern0pt}sgf{\isacharunderscore}{\kern0pt}accPhi}\ \isavar{k{\isadigit{0}}{\isachardot}{\kern0pt}{\isadigit{0}}}{\isacharparenright}{\kern0pt}\ \isactrlbold {\isasymcdot}\ \isavar{a}{\isacharparenright}{\kern0pt}}%
}%
\SNIP{SIGA-Paper-Statements:thm:sgf-acc-W-zero+1-0}{%
\isakeywordONE{thm}\isamarkupfalse%
\ sgf{\isacharunderscore}{\kern0pt}acc{\isacharunderscore}{\kern0pt}W{\isacharunderscore}{\kern0pt}zero%
\isanewline%
}%
\SNIP{SIGA-Paper-Statements:thm:sgf-acc-W-zero+1-1}{%
\isa{{\isasymlbrakk}\isaconst{sgf{\isacharunderscore}{\kern0pt}ex}\ \isavar{slt}\ \isavar{sR}\ \isavar{E}\ \isavar{ar}\ \isavar{lv}\ \isavar{ante}\ \isavar{k{\isadigit{0}}{\isachardot}{\kern0pt}{\isadigit{0}}}{\isacharsemicolon}{\kern0pt}\ {\isasymAnd}\isabound{x}\ \isabound{y}{\isachardot}{\kern0pt}\ \isavar{ante}\ \isavar{k{\isadigit{0}}{\isachardot}{\kern0pt}{\isadigit{0}}}\ {\isacharbrackleft}{\kern0pt}\isabound{x}{\isacharcomma}{\kern0pt}\ \isabound{y}{\isacharbrackright}{\kern0pt}\ {\isacharequal}{\kern0pt}\ \isactrlbold S\ \isabound{y}\ \isactrlbold {\isacharequal}{\kern0pt}\ \isabound{x}{\isacharsemicolon}{\kern0pt}\ \isaconst{wfcW}\ {\isacharparenleft}{\kern0pt}\isaconst{wftx}\ \isavar{E}{\isacharparenright}{\kern0pt}\ \isavar{{\isasymGamma}}{\isasymrbrakk}\ {\isasymLongrightarrow}\ \isaconst{prf{\isacharunderscore}{\kern0pt}derives{\isachardot}{\kern0pt}entails}\ {\isacharparenleft}{\kern0pt}\isaconst{sri{\isacharunderscore}{\kern0pt}host{\isachardot}{\kern0pt}sri{\isacharunderscore}{\kern0pt}derives}\ \isavar{E}\ \isavar{ar}\ \isavar{ante}\ {\isacharparenleft}{\kern0pt}\isaconst{sri{\isacharunderscore}{\kern0pt}tab{\isachardot}{\kern0pt}sgf{\isacharunderscore}{\kern0pt}gfix}\ \isavar{E}\ \isavar{ar}{\isacharparenright}{\kern0pt}\ {\isacharparenleft}{\kern0pt}{\isasymlambda}{\isacharunderscore}{\kern0pt}\ {\isacharunderscore}{\kern0pt}{\isachardot}{\kern0pt}\ {\isacharbrackleft}{\kern0pt}{\isacharbrackright}{\kern0pt}{\isacharparenright}{\kern0pt}{\isacharparenright}{\kern0pt}\ \isavar{{\isasymGamma}}\ {\isacharparenleft}{\kern0pt}\isaconst{sgf{\isacharunderscore}{\kern0pt}Gfix}\ {\isacharparenleft}{\kern0pt}\isaconst{sgf{\isacharunderscore}{\kern0pt}ex{\isachardot}{\kern0pt}sgf{\isacharunderscore}{\kern0pt}accPhi}\ \isavar{k{\isadigit{0}}{\isachardot}{\kern0pt}{\isadigit{0}}}{\isacharparenright}{\kern0pt}\ \isactrlbold {\isasymcdot}\ \isactrlbold {\isadigit{0}}{\isacharparenright}{\kern0pt}}%
}%
\SNIP{SIGA-Paper-Statements:thm:sgf-acc-W-suc+1-0}{%
\isakeywordONE{thm}\isamarkupfalse%
\ sgf{\isacharunderscore}{\kern0pt}acc{\isacharunderscore}{\kern0pt}W{\isacharunderscore}{\kern0pt}suc%
\isanewline%
}%
\SNIP{SIGA-Paper-Statements:thm:sgf-acc-W-suc+1-1}{%
\isa{{\isasymlbrakk}\isaconst{sgf{\isacharunderscore}{\kern0pt}ex}\ \isavar{slt}\ \isavar{sR}\ \isavar{E}\ \isavar{ar}\ \isavar{lv}\ \isavar{ante}\ \isavar{k{\isadigit{0}}{\isachardot}{\kern0pt}{\isadigit{0}}}{\isacharsemicolon}{\kern0pt}\ {\isasymAnd}\isabound{x}\ \isabound{y}{\isachardot}{\kern0pt}\ \isavar{ante}\ \isavar{k{\isadigit{0}}{\isachardot}{\kern0pt}{\isadigit{0}}}\ {\isacharbrackleft}{\kern0pt}\isabound{x}{\isacharcomma}{\kern0pt}\ \isabound{y}{\isacharbrackright}{\kern0pt}\ {\isacharequal}{\kern0pt}\ \isactrlbold S\ \isabound{y}\ \isactrlbold {\isacharequal}{\kern0pt}\ \isabound{x}{\isacharsemicolon}{\kern0pt}\ \isaconst{wfcW}\ {\isacharparenleft}{\kern0pt}\isaconst{wftx}\ \isavar{E}{\isacharparenright}{\kern0pt}\ \isavar{{\isasymGamma}}{\isacharsemicolon}{\kern0pt}\ \isaconst{prf{\isacharunderscore}{\kern0pt}derives{\isachardot}{\kern0pt}entails}\ {\isacharparenleft}{\kern0pt}\isaconst{sri{\isacharunderscore}{\kern0pt}host{\isachardot}{\kern0pt}sri{\isacharunderscore}{\kern0pt}derives}\ \isavar{E}\ \isavar{ar}\ \isavar{ante}\ {\isacharparenleft}{\kern0pt}\isaconst{sri{\isacharunderscore}{\kern0pt}tab{\isachardot}{\kern0pt}sgf{\isacharunderscore}{\kern0pt}gfix}\ \isavar{E}\ \isavar{ar}{\isacharparenright}{\kern0pt}\ {\isacharparenleft}{\kern0pt}{\isasymlambda}{\isacharunderscore}{\kern0pt}\ {\isacharunderscore}{\kern0pt}{\isachardot}{\kern0pt}\ {\isacharbrackleft}{\kern0pt}{\isacharbrackright}{\kern0pt}{\isacharparenright}{\kern0pt}{\isacharparenright}{\kern0pt}\ \isavar{{\isasymGamma}}\ {\isacharparenleft}{\kern0pt}\isavar{a}\ \isactrlbold N{\isacharparenright}{\kern0pt}{\isacharsemicolon}{\kern0pt}\ \isaconst{prf{\isacharunderscore}{\kern0pt}derives{\isachardot}{\kern0pt}entails}\ {\isacharparenleft}{\kern0pt}\isaconst{sri{\isacharunderscore}{\kern0pt}host{\isachardot}{\kern0pt}sri{\isacharunderscore}{\kern0pt}derives}\ \isavar{E}\ \isavar{ar}\ \isavar{ante}\ {\isacharparenleft}{\kern0pt}\isaconst{sri{\isacharunderscore}{\kern0pt}tab{\isachardot}{\kern0pt}sgf{\isacharunderscore}{\kern0pt}gfix}\ \isavar{E}\ \isavar{ar}{\isacharparenright}{\kern0pt}\ {\isacharparenleft}{\kern0pt}{\isasymlambda}{\isacharunderscore}{\kern0pt}\ {\isacharunderscore}{\kern0pt}{\isachardot}{\kern0pt}\ {\isacharbrackleft}{\kern0pt}{\isacharbrackright}{\kern0pt}{\isacharparenright}{\kern0pt}{\isacharparenright}{\kern0pt}\ \isavar{{\isasymGamma}}\ {\isacharparenleft}{\kern0pt}\isaconst{sgf{\isacharunderscore}{\kern0pt}Gfix}\ {\isacharparenleft}{\kern0pt}\isaconst{sgf{\isacharunderscore}{\kern0pt}ex{\isachardot}{\kern0pt}sgf{\isacharunderscore}{\kern0pt}accPhi}\ \isavar{k{\isadigit{0}}{\isachardot}{\kern0pt}{\isadigit{0}}}{\isacharparenright}{\kern0pt}\ \isactrlbold {\isasymcdot}\ \isavar{a}{\isacharparenright}{\kern0pt}{\isasymrbrakk}\ {\isasymLongrightarrow}\ \isaconst{prf{\isacharunderscore}{\kern0pt}derives{\isachardot}{\kern0pt}entails}\ {\isacharparenleft}{\kern0pt}\isaconst{sri{\isacharunderscore}{\kern0pt}host{\isachardot}{\kern0pt}sri{\isacharunderscore}{\kern0pt}derives}\ \isavar{E}\ \isavar{ar}\ \isavar{ante}\ {\isacharparenleft}{\kern0pt}\isaconst{sri{\isacharunderscore}{\kern0pt}tab{\isachardot}{\kern0pt}sgf{\isacharunderscore}{\kern0pt}gfix}\ \isavar{E}\ \isavar{ar}{\isacharparenright}{\kern0pt}\ {\isacharparenleft}{\kern0pt}{\isasymlambda}{\isacharunderscore}{\kern0pt}\ {\isacharunderscore}{\kern0pt}{\isachardot}{\kern0pt}\ {\isacharbrackleft}{\kern0pt}{\isacharbrackright}{\kern0pt}{\isacharparenright}{\kern0pt}{\isacharparenright}{\kern0pt}\ \isavar{{\isasymGamma}}\ {\isacharparenleft}{\kern0pt}\isaconst{sgf{\isacharunderscore}{\kern0pt}Gfix}\ {\isacharparenleft}{\kern0pt}\isaconst{sgf{\isacharunderscore}{\kern0pt}ex{\isachardot}{\kern0pt}sgf{\isacharunderscore}{\kern0pt}accPhi}\ \isavar{k{\isadigit{0}}{\isachardot}{\kern0pt}{\isadigit{0}}}{\isacharparenright}{\kern0pt}\ \isactrlbold {\isasymcdot}\ {\isacharparenleft}{\kern0pt}\isactrlbold S\ \isavar{a}{\isacharparenright}{\kern0pt}{\isacharparenright}{\kern0pt}}%
}%
\SNIP{SIGA-Paper-Statements:thm:sgf-acc-W-all+1-0}{%
\isakeywordONE{thm}\isamarkupfalse%
\ sgf{\isacharunderscore}{\kern0pt}acc{\isacharunderscore}{\kern0pt}W{\isacharunderscore}{\kern0pt}all%
\isanewline%
}%
\SNIP{SIGA-Paper-Statements:thm:sgf-acc-W-all+1-1}{%
\isa{{\isasymlbrakk}\isaconst{sgf{\isacharunderscore}{\kern0pt}ex}\ \isavar{slt}\ \isavar{sR}\ \isavar{E}\ \isavar{ar}\ \isavar{lv}\ \isavar{ante}\ \isavar{k{\isadigit{0}}{\isachardot}{\kern0pt}{\isadigit{0}}}{\isacharsemicolon}{\kern0pt}\ {\isasymAnd}\isabound{x}\ \isabound{y}{\isachardot}{\kern0pt}\ \isavar{ante}\ \isavar{k{\isadigit{0}}{\isachardot}{\kern0pt}{\isadigit{0}}}\ {\isacharbrackleft}{\kern0pt}\isabound{x}{\isacharcomma}{\kern0pt}\ \isabound{y}{\isacharbrackright}{\kern0pt}\ {\isacharequal}{\kern0pt}\ \isactrlbold S\ \isabound{y}\ \isactrlbold {\isacharequal}{\kern0pt}\ \isabound{x}{\isasymrbrakk}\ {\isasymLongrightarrow}\ \isaconst{prf{\isacharunderscore}{\kern0pt}derives{\isachardot}{\kern0pt}entails}\ {\isacharparenleft}{\kern0pt}\isaconst{sri{\isacharunderscore}{\kern0pt}host{\isachardot}{\kern0pt}sri{\isacharunderscore}{\kern0pt}derives}\ \isavar{E}\ \isavar{ar}\ \isavar{ante}\ {\isacharparenleft}{\kern0pt}\isaconst{sri{\isacharunderscore}{\kern0pt}tab{\isachardot}{\kern0pt}sgf{\isacharunderscore}{\kern0pt}gfix}\ \isavar{E}\ \isavar{ar}{\isacharparenright}{\kern0pt}\ {\isacharparenleft}{\kern0pt}{\isasymlambda}{\isacharunderscore}{\kern0pt}\ {\isacharunderscore}{\kern0pt}{\isachardot}{\kern0pt}\ {\isacharbrackleft}{\kern0pt}{\isacharbrackright}{\kern0pt}{\isacharparenright}{\kern0pt}{\isacharparenright}{\kern0pt}\ {\isasymemptyset}\ {\isacharparenleft}{\kern0pt}\isactrlbold A\ \isactrlbold {\isasymcdot}\ {\isacharparenleft}{\kern0pt}\isactrlbold {\isasymlambda}\isaconst{sgf{\isacharunderscore}{\kern0pt}Gfix}\ {\isacharparenleft}{\kern0pt}\isaconst{sgf{\isacharunderscore}{\kern0pt}ex{\isachardot}{\kern0pt}sgf{\isacharunderscore}{\kern0pt}accPhi}\ \isavar{k{\isadigit{0}}{\isachardot}{\kern0pt}{\isadigit{0}}}{\isacharparenright}{\kern0pt}\ \isactrlbold {\isasymcdot}\ \isactrlbold v\isactrlsub {\isadigit{0}}{\isacharparenright}{\kern0pt}{\isacharparenright}{\kern0pt}}%
}%
\SNIP{SIGA-Paper-Statements:thm:sgf-acc-TI+1-0}{%
\isakeywordONE{thm}\isamarkupfalse%
\ sgf{\isacharunderscore}{\kern0pt}acc{\isacharunderscore}{\kern0pt}TI%
\isanewline%
}%
\SNIP{SIGA-Paper-Statements:thm:sgf-acc-TI+1-1}{%
\isa{{\isasymlbrakk}\isaconst{sgf{\isacharunderscore}{\kern0pt}ex}\ \isavar{slt}\ \isavar{sR}\ \isavar{E}\ \isavar{ar}\ \isavar{lv}\ \isavar{ante}\ \isavar{k{\isadigit{0}}{\isachardot}{\kern0pt}{\isadigit{0}}}{\isacharsemicolon}{\kern0pt}\ {\isasymAnd}\isabound{x}\ \isabound{y}{\isachardot}{\kern0pt}\ \isavar{ante}\ \isavar{k{\isadigit{0}}{\isachardot}{\kern0pt}{\isadigit{0}}}\ {\isacharbrackleft}{\kern0pt}\isabound{x}{\isacharcomma}{\kern0pt}\ \isabound{y}{\isacharbrackright}{\kern0pt}\ {\isacharequal}{\kern0pt}\ \isactrlbold S\ \isabound{y}\ \isactrlbold {\isacharequal}{\kern0pt}\ \isabound{x}{\isacharsemicolon}{\kern0pt}\ \isaconst{prf{\isacharunderscore}{\kern0pt}derives{\isachardot}{\kern0pt}entails}\ {\isacharparenleft}{\kern0pt}\isaconst{sri{\isacharunderscore}{\kern0pt}host{\isachardot}{\kern0pt}sri{\isacharunderscore}{\kern0pt}derives}\ \isavar{E}\ \isavar{ar}\ \isavar{ante}\ {\isacharparenleft}{\kern0pt}\isaconst{sri{\isacharunderscore}{\kern0pt}tab{\isachardot}{\kern0pt}sgf{\isacharunderscore}{\kern0pt}gfix}\ \isavar{E}\ \isavar{ar}{\isacharparenright}{\kern0pt}\ {\isacharparenleft}{\kern0pt}{\isasymlambda}{\isacharunderscore}{\kern0pt}\ {\isacharunderscore}{\kern0pt}{\isachardot}{\kern0pt}\ {\isacharbrackleft}{\kern0pt}{\isacharbrackright}{\kern0pt}{\isacharparenright}{\kern0pt}{\isacharparenright}{\kern0pt}\ {\isacharparenleft}{\kern0pt}\isaconst{trmVar}\ \isavar{i}\ \isactrlbold N\ {\isasymtriangleright}\ \isaconst{sgf{\isacharunderscore}{\kern0pt}ex{\isachardot}{\kern0pt}sgf{\isacharunderscore}{\kern0pt}accBd}\ \isavar{k{\isadigit{0}}{\isachardot}{\kern0pt}{\isadigit{0}}}\ {\isacharparenleft}{\kern0pt}\isaconst{trmVar}\ \isavar{i}{\isacharparenright}{\kern0pt}\ {\isacharparenleft}{\kern0pt}\isactrlbold {\isasymlambda}\isavar{c}{\isacharparenright}{\kern0pt}\ {\isasymtriangleright}\ \isavar{{\isasymGamma}}{\isacharparenright}{\kern0pt}\ {\isacharparenleft}{\kern0pt}\isaconst{bsub}\ {\isacharparenleft}{\kern0pt}\isaconst{trmVar}\ \isavar{i}{\isacharparenright}{\kern0pt}\ \isavar{c}{\isacharparenright}{\kern0pt}{\isacharsemicolon}{\kern0pt}\ \isaconst{prf{\isacharunderscore}{\kern0pt}derives{\isachardot}{\kern0pt}entails}\ {\isacharparenleft}{\kern0pt}\isaconst{sri{\isacharunderscore}{\kern0pt}host{\isachardot}{\kern0pt}sri{\isacharunderscore}{\kern0pt}derives}\ \isavar{E}\ \isavar{ar}\ \isavar{ante}\ {\isacharparenleft}{\kern0pt}\isaconst{sri{\isacharunderscore}{\kern0pt}tab{\isachardot}{\kern0pt}sgf{\isacharunderscore}{\kern0pt}gfix}\ \isavar{E}\ \isavar{ar}{\isacharparenright}{\kern0pt}\ {\isacharparenleft}{\kern0pt}{\isasymlambda}{\isacharunderscore}{\kern0pt}\ {\isacharunderscore}{\kern0pt}{\isachardot}{\kern0pt}\ {\isacharbrackleft}{\kern0pt}{\isacharbrackright}{\kern0pt}{\isacharparenright}{\kern0pt}{\isacharparenright}{\kern0pt}\ \isavar{{\isasymGamma}}\ {\isacharparenleft}{\kern0pt}\isavar{x}\ \isactrlbold N{\isacharparenright}{\kern0pt}{\isacharsemicolon}{\kern0pt}\ \isaconst{wftx}\ \isavar{E}\ \isavar{c}{\isacharsemicolon}{\kern0pt}\ {\isasymnot}\ \isaconst{free}\ \isavar{i}\ \isavar{{\isasymGamma}}{\isacharsemicolon}{\kern0pt}\ {\isasymnot}\ \isaconst{free}\ \isavar{i}\ {\isacharparenleft}{\kern0pt}\isactrlbold {\isasymlambda}\isavar{c}{\isacharparenright}{\kern0pt}{\isasymrbrakk}\ {\isasymLongrightarrow}\ \isaconst{prf{\isacharunderscore}{\kern0pt}derives{\isachardot}{\kern0pt}entails}\ {\isacharparenleft}{\kern0pt}\isaconst{sri{\isacharunderscore}{\kern0pt}host{\isachardot}{\kern0pt}sri{\isacharunderscore}{\kern0pt}derives}\ \isavar{E}\ \isavar{ar}\ \isavar{ante}\ {\isacharparenleft}{\kern0pt}\isaconst{sri{\isacharunderscore}{\kern0pt}tab{\isachardot}{\kern0pt}sgf{\isacharunderscore}{\kern0pt}gfix}\ \isavar{E}\ \isavar{ar}{\isacharparenright}{\kern0pt}\ {\isacharparenleft}{\kern0pt}{\isasymlambda}{\isacharunderscore}{\kern0pt}\ {\isacharunderscore}{\kern0pt}{\isachardot}{\kern0pt}\ {\isacharbrackleft}{\kern0pt}{\isacharbrackright}{\kern0pt}{\isacharparenright}{\kern0pt}{\isacharparenright}{\kern0pt}\ \isavar{{\isasymGamma}}\ {\isacharparenleft}{\kern0pt}\isaconst{bsub}\ \isavar{x}\ \isavar{c}{\isacharparenright}{\kern0pt}}%
}%
\SNIP{SIGA-Paper-Statements:thm:sgf-acc-C-step+1-0}{%
\isakeywordONE{thm}\isamarkupfalse%
\ sgf{\isacharunderscore}{\kern0pt}acc{\isacharunderscore}{\kern0pt}C{\isacharunderscore}{\kern0pt}step%
\isanewline%
}%
\SNIP{SIGA-Paper-Statements:thm:sgf-acc-C-step+1-1}{%
\isa{{\isasymlbrakk}\isaconst{sgf{\isacharunderscore}{\kern0pt}ex}\ \isavar{slt}\ \isavar{sR}\ \isavar{E}\ \isavar{ar}\ \isavar{lv}\ \isavar{ante}\ \isavar{k{\isadigit{0}}{\isachardot}{\kern0pt}{\isadigit{0}}}{\isacharsemicolon}{\kern0pt}\ {\isasymAnd}\isabound{x}\ \isabound{y}{\isachardot}{\kern0pt}\ \isavar{ante}\ \isavar{k{\isadigit{0}}{\isachardot}{\kern0pt}{\isadigit{0}}}\ {\isacharbrackleft}{\kern0pt}\isabound{x}{\isacharcomma}{\kern0pt}\ \isabound{y}{\isacharbrackright}{\kern0pt}\ {\isacharequal}{\kern0pt}\ \isactrlbold S\ \isabound{y}\ \isactrlbold {\isacharequal}{\kern0pt}\ \isabound{x}{\isacharsemicolon}{\kern0pt}\ \isaconst{wfcW}\ {\isacharparenleft}{\kern0pt}\isaconst{wftx}\ \isavar{E}{\isacharparenright}{\kern0pt}\ \isavar{{\isasymGamma}}{\isasymrbrakk}\ {\isasymLongrightarrow}\ \isaconst{prf{\isacharunderscore}{\kern0pt}derives{\isachardot}{\kern0pt}entails}\ {\isacharparenleft}{\kern0pt}\isaconst{sri{\isacharunderscore}{\kern0pt}host{\isachardot}{\kern0pt}sri{\isacharunderscore}{\kern0pt}derives}\ \isavar{E}\ \isavar{ar}\ \isavar{ante}\ {\isacharparenleft}{\kern0pt}\isaconst{sri{\isacharunderscore}{\kern0pt}tab{\isachardot}{\kern0pt}sgf{\isacharunderscore}{\kern0pt}gfix}\ \isavar{E}\ \isavar{ar}{\isacharparenright}{\kern0pt}\ {\isacharparenleft}{\kern0pt}{\isasymlambda}{\isacharunderscore}{\kern0pt}\ {\isacharunderscore}{\kern0pt}{\isachardot}{\kern0pt}\ {\isacharbrackleft}{\kern0pt}{\isacharbrackright}{\kern0pt}{\isacharparenright}{\kern0pt}{\isacharparenright}{\kern0pt}\ {\isacharparenleft}{\kern0pt}\isaconst{trmVar}\ \isavar{i}\ \isactrlbold N\ {\isasymtriangleright}\ \isaconst{sgf{\isacharunderscore}{\kern0pt}ex{\isachardot}{\kern0pt}sgf{\isacharunderscore}{\kern0pt}accBd}\ \isavar{k{\isadigit{0}}{\isachardot}{\kern0pt}{\isadigit{0}}}\ {\isacharparenleft}{\kern0pt}\isaconst{trmVar}\ \isavar{i}{\isacharparenright}{\kern0pt}\ {\isacharparenleft}{\kern0pt}\isactrlbold {\isasymlambda}\isaconst{sgf{\isacharunderscore}{\kern0pt}accC}{\isacharparenright}{\kern0pt}\ {\isasymtriangleright}\ \isavar{{\isasymGamma}}{\isacharparenright}{\kern0pt}\ {\isacharparenleft}{\kern0pt}\isaconst{bsub}\ {\isacharparenleft}{\kern0pt}\isaconst{trmVar}\ \isavar{i}{\isacharparenright}{\kern0pt}\ \isaconst{sgf{\isacharunderscore}{\kern0pt}accC}{\isacharparenright}{\kern0pt}}%
}%
\SNIP{SIGA-Paper-Statements:thm:sgf-acc-no-self-succ+1-0}{%
\isakeywordONE{thm}\isamarkupfalse%
\ sgf{\isacharunderscore}{\kern0pt}acc{\isacharunderscore}{\kern0pt}no{\isacharunderscore}{\kern0pt}self{\isacharunderscore}{\kern0pt}succ%
\isanewline%
}%
\SNIP{SIGA-Paper-Statements:thm:sgf-acc-no-self-succ+1-1}{%
\isa{{\isasymlbrakk}\isaconst{sgf{\isacharunderscore}{\kern0pt}ex}\ \isavar{slt}\ \isavar{sR}\ \isavar{E}\ \isavar{ar}\ \isavar{lv}\ \isavar{ante}\ \isavar{k{\isadigit{0}}{\isachardot}{\kern0pt}{\isadigit{0}}}{\isacharsemicolon}{\kern0pt}\ {\isasymAnd}\isabound{x}\ \isabound{y}{\isachardot}{\kern0pt}\ \isavar{ante}\ \isavar{k{\isadigit{0}}{\isachardot}{\kern0pt}{\isadigit{0}}}\ {\isacharbrackleft}{\kern0pt}\isabound{x}{\isacharcomma}{\kern0pt}\ \isabound{y}{\isacharbrackright}{\kern0pt}\ {\isacharequal}{\kern0pt}\ \isactrlbold S\ \isabound{y}\ \isactrlbold {\isacharequal}{\kern0pt}\ \isabound{x}{\isasymrbrakk}\ {\isasymLongrightarrow}\ \isaconst{prf{\isacharunderscore}{\kern0pt}derives{\isachardot}{\kern0pt}entails}\ {\isacharparenleft}{\kern0pt}\isaconst{sri{\isacharunderscore}{\kern0pt}host{\isachardot}{\kern0pt}sri{\isacharunderscore}{\kern0pt}derives}\ \isavar{E}\ \isavar{ar}\ \isavar{ante}\ {\isacharparenleft}{\kern0pt}\isaconst{sri{\isacharunderscore}{\kern0pt}tab{\isachardot}{\kern0pt}sgf{\isacharunderscore}{\kern0pt}gfix}\ \isavar{E}\ \isavar{ar}{\isacharparenright}{\kern0pt}\ {\isacharparenleft}{\kern0pt}{\isasymlambda}{\isacharunderscore}{\kern0pt}\ {\isacharunderscore}{\kern0pt}{\isachardot}{\kern0pt}\ {\isacharbrackleft}{\kern0pt}{\isacharbrackright}{\kern0pt}{\isacharparenright}{\kern0pt}{\isacharparenright}{\kern0pt}\ {\isasymemptyset}\ {\isacharparenleft}{\kern0pt}\isactrlbold A\ \isactrlbold {\isasymcdot}\ {\isacharparenleft}{\kern0pt}\isactrlbold {\isasymlambda}{\isacharparenleft}{\kern0pt}\isactrlbold {\isasymnot}\isactrlbold v\isactrlsub {\isadigit{0}}\ \isactrlbold {\isacharequal}{\kern0pt}\ \isactrlbold S\ \isactrlbold v\isactrlsub {\isadigit{0}}{\isacharparenright}{\kern0pt}{\isacharparenright}{\kern0pt}{\isacharparenright}{\kern0pt}}%
}%
\SNIP{SIGA-Paper-Statements:context:sgf-hostG+1-0}{%
\isakeywordONE{context}\isamarkupfalse%
\ sgf{\isacharunderscore}{\kern0pt}hostG%
}%
\SNIP{SIGA-Paper-Statements:thm:sgv-Lgen+1-0}{%
\isakeywordONE{thm}\isamarkupfalse%
\ sgv{\isacharunderscore}{\kern0pt}Lgen%
\isanewline%
}%
\SNIP{SIGA-Paper-Statements:thm:sgv-Lgen+1-1}{%
\isa{{\isasymlbrakk}\isaconst{sgf{\isacharunderscore}{\kern0pt}hostG}\ \isavar{slt}\ \isavar{sR}\ \isavar{E}\ \isavar{ar}\ \isavar{lv}\ \isavar{ante}\ \isavar{X}\ \isavar{bnd}{\isacharsemicolon}{\kern0pt}\ \isaconst{wfcW}\ {\isacharparenleft}{\kern0pt}\isaconst{wftx}\ \isavar{E}{\isacharparenright}{\kern0pt}\ \isavar{{\isasymGamma}}{\isacharsemicolon}{\kern0pt}\ \isaconst{wft}\ \isavar{c}{\isacharsemicolon}{\kern0pt}\ \isaconst{wft}\ \isavar{d}{\isacharsemicolon}{\kern0pt}\ \isaconst{prf{\isacharunderscore}{\kern0pt}derives{\isachardot}{\kern0pt}entails}\ {\isacharparenleft}{\kern0pt}\isaconst{sri{\isacharunderscore}{\kern0pt}host{\isachardot}{\kern0pt}sri{\isacharunderscore}{\kern0pt}derives}\ \isavar{E}\ \isavar{ar}\ \isavar{ante}\ \isavar{X}\ \isavar{bnd}{\isacharparenright}{\kern0pt}\ \isavar{{\isasymGamma}}\ {\isacharparenleft}{\kern0pt}\isavar{c}\ \isactrlbold N{\isacharparenright}{\kern0pt}{\isacharsemicolon}{\kern0pt}\ \isaconst{prf{\isacharunderscore}{\kern0pt}derives{\isachardot}{\kern0pt}entails}\ {\isacharparenleft}{\kern0pt}\isaconst{sri{\isacharunderscore}{\kern0pt}host{\isachardot}{\kern0pt}sri{\isacharunderscore}{\kern0pt}derives}\ \isavar{E}\ \isavar{ar}\ \isavar{ante}\ \isavar{X}\ \isavar{bnd}{\isacharparenright}{\kern0pt}\ \isavar{{\isasymGamma}}\ {\isacharparenleft}{\kern0pt}\isavar{d}\ \isactrlbold N{\isacharparenright}{\kern0pt}{\isacharsemicolon}{\kern0pt}\ \isaconst{prf{\isacharunderscore}{\kern0pt}derives{\isachardot}{\kern0pt}entails}\ {\isacharparenleft}{\kern0pt}\isaconst{sri{\isacharunderscore}{\kern0pt}host{\isachardot}{\kern0pt}sri{\isacharunderscore}{\kern0pt}derives}\ \isavar{E}\ \isavar{ar}\ \isavar{ante}\ \isavar{X}\ \isavar{bnd}{\isacharparenright}{\kern0pt}\ \isavar{{\isasymGamma}}\ {\isacharparenleft}{\kern0pt}\isaconst{vAcc}\ \isactrlbold {\isasymcdot}\ \isavar{d}{\isacharparenright}{\kern0pt}{\isacharsemicolon}{\kern0pt}\ {\isasymAnd}\isabound{{\isasymDelta}}\ \isabound{c{\isacharprime}{\kern0pt}}\ \isabound{e{\isacharprime}{\kern0pt}}{\isachardot}{\kern0pt}\ {\isasymlbrakk}\isaconst{wfcW}\ {\isacharparenleft}{\kern0pt}\isaconst{wftx}\ \isavar{E}{\isacharparenright}{\kern0pt}\ \isabound{{\isasymDelta}}{\isacharsemicolon}{\kern0pt}\ {\isasymAnd}\isabound{{\isasymphi}}{\isachardot}{\kern0pt}\ \isaconst{prf{\isacharunderscore}{\kern0pt}derives{\isachardot}{\kern0pt}entails}\ {\isacharparenleft}{\kern0pt}\isaconst{sri{\isacharunderscore}{\kern0pt}host{\isachardot}{\kern0pt}sri{\isacharunderscore}{\kern0pt}derives}\ \isavar{E}\ \isavar{ar}\ \isavar{ante}\ \isavar{X}\ \isavar{bnd}{\isacharparenright}{\kern0pt}\ \isavar{{\isasymGamma}}\ \isabound{{\isasymphi}}\ {\isasymLongrightarrow}\ \isaconst{prf{\isacharunderscore}{\kern0pt}derives{\isachardot}{\kern0pt}entails}\ {\isacharparenleft}{\kern0pt}\isaconst{sri{\isacharunderscore}{\kern0pt}host{\isachardot}{\kern0pt}sri{\isacharunderscore}{\kern0pt}derives}\ \isavar{E}\ \isavar{ar}\ \isavar{ante}\ \isavar{X}\ \isavar{bnd}{\isacharparenright}{\kern0pt}\ \isabound{{\isasymDelta}}\ \isabound{{\isasymphi}}{\isacharsemicolon}{\kern0pt}\ \isaconst{wft}\ \isabound{c{\isacharprime}{\kern0pt}}{\isacharsemicolon}{\kern0pt}\ \isaconst{prf{\isacharunderscore}{\kern0pt}derives{\isachardot}{\kern0pt}entails}\ {\isacharparenleft}{\kern0pt}\isaconst{sri{\isacharunderscore}{\kern0pt}host{\isachardot}{\kern0pt}sri{\isacharunderscore}{\kern0pt}derives}\ \isavar{E}\ \isavar{ar}\ \isavar{ante}\ \isavar{X}\ \isavar{bnd}{\isacharparenright}{\kern0pt}\ \isabound{{\isasymDelta}}\ {\isacharparenleft}{\kern0pt}\isabound{c{\isacharprime}{\kern0pt}}\ \isactrlbold N{\isacharparenright}{\kern0pt}{\isacharsemicolon}{\kern0pt}\ \isaconst{prf{\isacharunderscore}{\kern0pt}derives{\isachardot}{\kern0pt}entails}\ {\isacharparenleft}{\kern0pt}\isaconst{sri{\isacharunderscore}{\kern0pt}host{\isachardot}{\kern0pt}sri{\isacharunderscore}{\kern0pt}derives}\ \isavar{E}\ \isavar{ar}\ \isavar{ante}\ \isavar{X}\ \isavar{bnd}{\isacharparenright}{\kern0pt}\ \isabound{{\isasymDelta}}\ {\isacharparenleft}{\kern0pt}\isaconst{vOp}\ \isactrlbold {\isasymcdot}\ \isabound{c{\isacharprime}{\kern0pt}}\ \isactrlbold {\isasymcdot}\ \isavar{c}{\isacharparenright}{\kern0pt}{\isacharsemicolon}{\kern0pt}\ \isaconst{wft}\ \isabound{e{\isacharprime}{\kern0pt}}{\isacharsemicolon}{\kern0pt}\ \isaconst{prf{\isacharunderscore}{\kern0pt}derives{\isachardot}{\kern0pt}entails}\ {\isacharparenleft}{\kern0pt}\isaconst{sri{\isacharunderscore}{\kern0pt}host{\isachardot}{\kern0pt}sri{\isacharunderscore}{\kern0pt}derives}\ \isavar{E}\ \isavar{ar}\ \isavar{ante}\ \isavar{X}\ \isavar{bnd}{\isacharparenright}{\kern0pt}\ \isabound{{\isasymDelta}}\ {\isacharparenleft}{\kern0pt}\isabound{e{\isacharprime}{\kern0pt}}\ \isactrlbold N{\isacharparenright}{\kern0pt}{\isacharsemicolon}{\kern0pt}\ \isaconst{prf{\isacharunderscore}{\kern0pt}derives{\isachardot}{\kern0pt}entails}\ {\isacharparenleft}{\kern0pt}\isaconst{sri{\isacharunderscore}{\kern0pt}host{\isachardot}{\kern0pt}sri{\isacharunderscore}{\kern0pt}derives}\ \isavar{E}\ \isavar{ar}\ \isavar{ante}\ \isavar{X}\ \isavar{bnd}{\isacharparenright}{\kern0pt}\ \isabound{{\isasymDelta}}\ {\isacharparenleft}{\kern0pt}\isaconst{vAcc}\ \isactrlbold {\isasymcdot}\ \isabound{e{\isacharprime}{\kern0pt}}{\isacharparenright}{\kern0pt}{\isasymrbrakk}\ {\isasymLongrightarrow}\ \isaconst{prf{\isacharunderscore}{\kern0pt}derives{\isachardot}{\kern0pt}entails}\ {\isacharparenleft}{\kern0pt}\isaconst{sri{\isacharunderscore}{\kern0pt}host{\isachardot}{\kern0pt}sri{\isacharunderscore}{\kern0pt}derives}\ \isavar{E}\ \isavar{ar}\ \isavar{ante}\ \isavar{X}\ \isavar{bnd}{\isacharparenright}{\kern0pt}\ \isabound{{\isasymDelta}}\ {\isacharparenleft}{\kern0pt}\isaconst{RC}\ \isabound{c{\isacharprime}{\kern0pt}}\ \isabound{e{\isacharprime}{\kern0pt}}{\isacharparenright}{\kern0pt}{\isasymrbrakk}\ {\isasymLongrightarrow}\ \isaconst{prf{\isacharunderscore}{\kern0pt}derives{\isachardot}{\kern0pt}entails}\ {\isacharparenleft}{\kern0pt}\isaconst{sri{\isacharunderscore}{\kern0pt}host{\isachardot}{\kern0pt}sri{\isacharunderscore}{\kern0pt}derives}\ \isavar{E}\ \isavar{ar}\ \isavar{ante}\ \isavar{X}\ \isavar{bnd}{\isacharparenright}{\kern0pt}\ \isavar{{\isasymGamma}}\ {\isacharparenleft}{\kern0pt}\isaconst{RC}\ \isavar{c}\ \isavar{d}{\isacharparenright}{\kern0pt}}%
}%
\SNIP{SIGA-Paper-Statements:context:sgv-exG+3-0}{%
\isakeywordONE{context}\isamarkupfalse%
\ sgv{\isacharunderscore}{\kern0pt}exG%
}%
\SNIP{SIGA-Paper-Statements:thm:sgv-giv-incl+1-0}{%
\isakeywordONE{thm}\isamarkupfalse%
\ sgv{\isacharunderscore}{\kern0pt}giv{\isacharunderscore}{\kern0pt}incl%
\isanewline%
}%
\SNIP{SIGA-Paper-Statements:thm:sgv-giv-incl+1-1}{%
\isa{{\isasymlbrakk}\isaconst{sgv{\isacharunderscore}{\kern0pt}exG}\ \isavar{slt}\ \isavar{sR}\ \isavar{E}\ \isavar{ar}\ \isavar{lv}\ \isavar{ante}\ \isavar{X}\ \isavar{kV}{\isacharsemicolon}{\kern0pt}\ \isaconst{prf{\isacharunderscore}{\kern0pt}derives{\isachardot}{\kern0pt}entails}\ {\isacharparenleft}{\kern0pt}\isaconst{giv{\isacharunderscore}{\kern0pt}calc{\isachardot}{\kern0pt}givR}\ \isaconst{vOp}{\isacharparenright}{\kern0pt}\ \isavar{{\isasymGamma}}\ \isavar{c}{\isasymrbrakk}\ {\isasymLongrightarrow}\ \isaconst{prf{\isacharunderscore}{\kern0pt}derives{\isachardot}{\kern0pt}entails}\ {\isacharparenleft}{\kern0pt}\isaconst{sri{\isacharunderscore}{\kern0pt}host{\isachardot}{\kern0pt}sri{\isacharunderscore}{\kern0pt}derives}\ \isavar{E}\ \isavar{ar}\ \isavar{ante}\ \isavar{X}\ {\isacharparenleft}{\kern0pt}{\isasymlambda}{\isacharunderscore}{\kern0pt}\ {\isacharunderscore}{\kern0pt}{\isachardot}{\kern0pt}\ {\isacharbrackleft}{\kern0pt}{\isacharbrackright}{\kern0pt}{\isacharparenright}{\kern0pt}{\isacharparenright}{\kern0pt}\ \isavar{{\isasymGamma}}\ \isavar{c}}%
}%
\SNIP{SIGA-Paper-Statements:context:sri-tab+8-0}{%
\isakeywordONE{context}\isamarkupfalse%
\ sri{\isacharunderscore}{\kern0pt}tab%
}%
\SNIP{SIGA-Paper-Statements:thm:sdt-decidedW-of-decided+1-0}{%
\isakeywordONE{thm}\isamarkupfalse%
\ sdt{\isacharunderscore}{\kern0pt}decidedW{\isacharunderscore}{\kern0pt}of{\isacharunderscore}{\kern0pt}decided%
\isanewline%
}%
\SNIP{SIGA-Paper-Statements:thm:sdt-decidedW-of-decided+1-1}{%
\isa{{\isasymlbrakk}\isaconst{sri{\isacharunderscore}{\kern0pt}tab}\ \isavar{slt}\ \isavar{sR}\ \isavar{E}\ \isavar{ar}\ \isavar{lv}\ \isavar{ante}{\isacharsemicolon}{\kern0pt}\ \isaconst{sri{\isacharunderscore}{\kern0pt}tab{\isachardot}{\kern0pt}sdt{\isacharunderscore}{\kern0pt}decided}\ \isavar{E}\ \isavar{ar}\ \isavar{ante}\ \isavar{ent}{\isasymrbrakk}\ {\isasymLongrightarrow}\ \isaconst{sri{\isacharunderscore}{\kern0pt}tab{\isachardot}{\kern0pt}sdt{\isacharunderscore}{\kern0pt}decidedW}\ \isavar{E}\ \isavar{ar}\ \isavar{ante}\ \isavar{ent}}%
}%
\SNIP{SIGA-Paper-Statements:thm:c3x-ix-fin+1-0}{%
\isakeywordONE{thm}\isamarkupfalse%
\ c{\isadigit{3}}x{\isacharunderscore}{\kern0pt}ix{\isacharunderscore}{\kern0pt}fin%
\isanewline%
}%
\SNIP{SIGA-Paper-Statements:thm:c3x-ix-fin+1-1}{%
\isa{{\isasymlbrakk}\isaconst{sri{\isacharunderscore}{\kern0pt}tab}\ \isavar{slt}\ \isavar{sR}\ \isavar{E}\ \isavar{ar}\ \isavar{lv}\ \isavar{ante}{\isacharsemicolon}{\kern0pt}\ \isaconst{set}\ \isavar{ks}\ {\isacharequal}{\kern0pt}\ \isavar{E}{\isasymrbrakk}\ {\isasymLongrightarrow}\ \isaconst{c{\isadigit{3}}x{\isacharunderscore}{\kern0pt}ix}\ \isavar{slt}\ \isavar{sR}\ \isavar{E}\ \isavar{ar}\ \isavar{lv}\ \isavar{ante}\ {\isacharparenleft}{\kern0pt}\isaconst{finMemIdx}\ \isavar{ks}{\isacharparenright}{\kern0pt}\ {\isacharparenleft}{\kern0pt}\isaconst{finTabIdx}\ \isavar{ks}\ \isavar{ar}{\isacharparenright}{\kern0pt}\ {\isacharparenleft}{\kern0pt}\isaconst{finTabIdx}\ \isavar{ks}\ {\isacharparenleft}{\kern0pt}{\isasymlambda}\isabound{k}{\isachardot}{\kern0pt}\ {\isasymlbrace}\isavar{ante}\ \isabound{k}\ {\isacharparenleft}{\kern0pt}\isaconst{map}\ \isaconst{trmVar}\ {\isacharbrackleft}{\kern0pt}{\isadigit{0}}{\isachardot}{\kern0pt}{\isachardot}{\kern0pt}{\isacharless}{\kern0pt}\isavar{ar}\ \isabound{k}{\isacharbrackright}{\kern0pt}{\isacharparenright}{\kern0pt}{\isasymrbrace}{\isacharparenright}{\kern0pt}{\isacharparenright}{\kern0pt}}%
}%
\SNIP{SIGA-Paper-Statements:thm:sgsi-indI+1-0}{%
\isakeywordONE{thm}\isamarkupfalse%
\ sgsi{\isacharunderscore}{\kern0pt}indI%
\isanewline%
}%
\SNIP{SIGA-Paper-Statements:thm:sgsi-indI+1-1}{%
\isa{{\isasymlbrakk}\isaconst{sri{\isacharunderscore}{\kern0pt}tab}\ \isavar{slt}\ \isavar{sR}\ \isavar{E}\ \isavar{ar}\ \isavar{lv}\ \isavar{ante}{\isacharsemicolon}{\kern0pt}\ \isavar{P}\ {\isasymC}{\isasymlbrakk}\isavar{{\isasymGamma}}\ {\isasymturnstile}\ \isaconst{sri{\isacharunderscore}{\kern0pt}F}\ {\isadigit{1}}{\isadigit{0}}\ {\isacharbrackleft}{\kern0pt}\isavar{t}{\isacharbrackright}{\kern0pt}\ {\isacharparenleft}{\kern0pt}\isactrlbold {\isadigit{0}}\ \isactrlbold {\isacharequal}{\kern0pt}\ \isactrlbold n{\isadigit{1}}{\isacharparenright}{\kern0pt}{\isasymrbrakk}{\isacharsemicolon}{\kern0pt}\ \isavar{P}\ {\isasymC}{\isasymlbrakk}\isavar{{\isasymGamma}}\ {\isasymturnstile}\ \isavar{t}\ \isactrlbold N{\isasymrbrakk}{\isacharsemicolon}{\kern0pt}\ \isavar{P}\ {\isasymC}{\isasymlbrakk}\isaconst{trmVar}\ \isavar{i}\ \isactrlbold N\ {\isasymtriangleright}\ \isactrlbold {\isasymnot}\isaconst{sgsi{\isacharunderscore}{\kern0pt}anteS}\ \isavar{c}\ {\isacharparenleft}{\kern0pt}\isaconst{trmVar}\ \isavar{i}{\isacharparenright}{\kern0pt}\ {\isasymtriangleright}\ {\isasymemptyset}\ {\isasymturnstile}\ \isaconst{bsub}\ {\isacharparenleft}{\kern0pt}\isaconst{trmVar}\ \isavar{i}{\isacharparenright}{\kern0pt}\ \isavar{c}{\isasymrbrakk}{\isacharsemicolon}{\kern0pt}\ \isaconst{wftx}\ \isavar{E}\ \isavar{c}{\isacharsemicolon}{\kern0pt}\ \isaconst{Syntax{\isacharunderscore}{\kern0pt}Term{\isachardot}{\kern0pt}closed}\ {\isacharparenleft}{\kern0pt}\isactrlbold {\isasymlambda}\isavar{c}{\isacharparenright}{\kern0pt}{\isasymrbrakk}\ {\isasymLongrightarrow}\ \isaconst{sri{\isacharunderscore}{\kern0pt}tab{\isachardot}{\kern0pt}sgsi{\isacharunderscore}{\kern0pt}ind}\ \isavar{E}\ \isavar{P}\ \isavar{{\isasymGamma}}\ {\isacharparenleft}{\kern0pt}\isaconst{bsub}\ \isavar{t}\ \isavar{c}{\isacharparenright}{\kern0pt}}%
}%
\SNIP{SIGA-Paper-Statements:context:sgf-host+4-0}{%
\isakeywordONE{context}\isamarkupfalse%
\ sgf{\isacharunderscore}{\kern0pt}host%
}%
\SNIP{SIGA-Paper-Statements:thm:sgc-ConRGA-of-gentzen+1-0}{%
\isakeywordONE{thm}\isamarkupfalse%
\ sgc{\isacharunderscore}{\kern0pt}ConRGA{\isacharunderscore}{\kern0pt}of{\isacharunderscore}{\kern0pt}gentzen%
\isanewline%
}%
\SNIP{SIGA-Paper-Statements:thm:sgc-ConRGA-of-gentzen+1-1}{%
\isa{{\isasymlbrakk}\isaconst{sgf{\isacharunderscore}{\kern0pt}host}\ \isavar{slt}\ \isavar{sR}\ \isavar{E}\ \isavar{ar}\ \isavar{lv}\ \isavar{ante}{\isacharsemicolon}{\kern0pt}\ \isaconst{GRed}\ \isavar{r}\ \isavar{od}\ \isavar{lt}{\isacharsemicolon}{\kern0pt}\ \isaconst{gzIter}\ \isavar{F}\ \isavar{r}{\isacharsemicolon}{\kern0pt}\ \isaconst{entails}\ {\isasymemptyset}\ {\isacharparenleft}{\kern0pt}\isactrlbold A\ \isactrlbold {\isasymcdot}\ {\isacharparenleft}{\kern0pt}\isactrlbold {\isasymlambda}{\isacharparenleft}{\kern0pt}\isavar{od}\ \isactrlbold {\isasymcdot}\ \isactrlbold v\isactrlsub {\isadigit{0}}\ \isactrlbold N{\isacharparenright}{\kern0pt}{\isacharparenright}{\kern0pt}{\isacharparenright}{\kern0pt}{\isacharsemicolon}{\kern0pt}\ \isaconst{entails}\ {\isasymemptyset}\ {\isacharparenleft}{\kern0pt}\isaconst{gzCmpR}\ \isavar{R}\ \isavar{lt}{\isacharparenright}{\kern0pt}{\isacharsemicolon}{\kern0pt}\ \isaconst{Syntax{\isacharunderscore}{\kern0pt}Term{\isachardot}{\kern0pt}closed}\ \isavar{R}{\isacharsemicolon}{\kern0pt}\ \isaconst{wft}\ \isavar{R}{\isacharsemicolon}{\kern0pt}\ \isaconst{prf{\isacharunderscore}{\kern0pt}derives{\isachardot}{\kern0pt}entails}\ {\isacharparenleft}{\kern0pt}\isaconst{sri{\isacharunderscore}{\kern0pt}host{\isachardot}{\kern0pt}sri{\isacharunderscore}{\kern0pt}derives}\ \isavar{E}\ \isavar{ar}\ \isavar{ante}\ {\isacharparenleft}{\kern0pt}\isaconst{sri{\isacharunderscore}{\kern0pt}tab{\isachardot}{\kern0pt}sgf{\isacharunderscore}{\kern0pt}gfix}\ \isavar{E}\ \isavar{ar}{\isacharparenright}{\kern0pt}\ \isavar{bnd}{\isacharparenright}{\kern0pt}\ {\isasymemptyset}\ {\isacharparenleft}{\kern0pt}\isaconst{trmWF}\ \isaconst{trmNatD}\ \isavar{R}{\isacharparenright}{\kern0pt}{\isasymrbrakk}\ {\isasymLongrightarrow}\ \isaconst{prf{\isacharunderscore}{\kern0pt}derives{\isachardot}{\kern0pt}entails}\ {\isacharparenleft}{\kern0pt}\isaconst{sri{\isacharunderscore}{\kern0pt}host{\isachardot}{\kern0pt}sri{\isacharunderscore}{\kern0pt}derives}\ \isavar{E}\ \isavar{ar}\ \isavar{ante}\ {\isacharparenleft}{\kern0pt}\isaconst{sri{\isacharunderscore}{\kern0pt}tab{\isachardot}{\kern0pt}sgf{\isacharunderscore}{\kern0pt}gfix}\ \isavar{E}\ \isavar{ar}{\isacharparenright}{\kern0pt}\ \isavar{bnd}{\isacharparenright}{\kern0pt}\ {\isasymemptyset}\ \isaconst{ConRGA}}%
}%
\SNIP{SIGA-Paper-Statements:thm:sgc-B87-T+1-0}{%
\isakeywordONE{thm}\isamarkupfalse%
\ sgc{\isacharunderscore}{\kern0pt}B{\isadigit{8}}{\isadigit{7}}{\isacharunderscore}{\kern0pt}T%
\isanewline%
}%
\SNIP{SIGA-Paper-Statements:thm:sgc-B87-T+1-1}{%
\isa{{\isasymlbrakk}\isaconst{sgf{\isacharunderscore}{\kern0pt}host}\ \isavar{slt}\ \isavar{sR}\ \isavar{E}\ \isavar{ar}\ \isavar{lv}\ \isavar{ante}{\isacharsemicolon}{\kern0pt}\ \isaconst{prf{\isacharunderscore}{\kern0pt}derives{\isachardot}{\kern0pt}entails}\ {\isacharparenleft}{\kern0pt}\isaconst{sri{\isacharunderscore}{\kern0pt}host{\isachardot}{\kern0pt}sri{\isacharunderscore}{\kern0pt}derives}\ \isavar{E}\ \isavar{ar}\ \isavar{ante}\ {\isacharparenleft}{\kern0pt}\isaconst{sri{\isacharunderscore}{\kern0pt}tab{\isachardot}{\kern0pt}sgf{\isacharunderscore}{\kern0pt}gfix}\ \isavar{E}\ \isavar{ar}{\isacharparenright}{\kern0pt}\ \isavar{bnd}{\isacharparenright}{\kern0pt}\ {\isasymemptyset}\ {\isacharparenleft}{\kern0pt}\isaconst{trmWF}\ \isaconst{trmNatD}\ {\isacharparenleft}{\kern0pt}\isaconst{oOpCK}\ \isavar{k}{\isacharparenright}{\kern0pt}{\isacharparenright}{\kern0pt}{\isasymrbrakk}\ {\isasymLongrightarrow}\ \isaconst{prf{\isacharunderscore}{\kern0pt}derives{\isachardot}{\kern0pt}entails}\ {\isacharparenleft}{\kern0pt}\isaconst{sri{\isacharunderscore}{\kern0pt}host{\isachardot}{\kern0pt}sri{\isacharunderscore}{\kern0pt}derives}\ \isavar{E}\ \isavar{ar}\ \isavar{ante}\ {\isacharparenleft}{\kern0pt}\isaconst{sri{\isacharunderscore}{\kern0pt}tab{\isachardot}{\kern0pt}sgf{\isacharunderscore}{\kern0pt}gfix}\ \isavar{E}\ \isavar{ar}{\isacharparenright}{\kern0pt}\ \isavar{bnd}{\isacharparenright}{\kern0pt}\ {\isasymemptyset}\ {\isacharparenleft}{\kern0pt}\isaconst{sgcT}\ \isavar{k}{\isacharparenright}{\kern0pt}}%
}%
\SNIP{SIGA-Paper-Statements:context:sri-tab-re+4-0}{%
\isakeywordONE{context}\isamarkupfalse%
\ sri{\isacharunderscore}{\kern0pt}tab{\isacharunderscore}{\kern0pt}re%
}%
\SNIP{SIGA-Paper-Statements:thm:hg2-goedel2-host+1-0}{%
\isakeywordONE{thm}\isamarkupfalse%
\ hg{\isadigit{2}}{\isacharunderscore}{\kern0pt}goedel{\isadigit{2}}{\isacharunderscore}{\kern0pt}host%
\isanewline%
}%
\SNIP{SIGA-Paper-Statements:thm:hg2-goedel2-host+1-1}{%
\isa{{\isasymlbrakk}\isaconst{sri{\isacharunderscore}{\kern0pt}tab{\isacharunderscore}{\kern0pt}re}\ \isavar{slt}\ \isavar{sR}\ \isavar{E}\ \isavar{ar}\ \isavar{lv}\ \isavar{ante}\ \isavar{arC}\ \isavar{anteC}{\isacharsemicolon}{\kern0pt}\ \isaconst{c{\isadigit{3}}x{\isacharunderscore}{\kern0pt}ix}\ \isavar{slt}\ \isavar{sR}\ \isavar{E}\ \isavar{ar}\ \isavar{lv}\ \isavar{ante}\ \isavar{Mi}\ \isavar{Ar}\ \isavar{Tm}{\isacharsemicolon}{\kern0pt}\ {\isasymnot}\ \isaconst{prf{\isacharunderscore}{\kern0pt}derives{\isachardot}{\kern0pt}entails}\ {\isacharparenleft}{\kern0pt}\isaconst{sri{\isacharunderscore}{\kern0pt}host{\isachardot}{\kern0pt}sri{\isacharunderscore}{\kern0pt}derives}\ \isavar{E}\ \isavar{ar}\ \isavar{ante}\ {\isacharparenleft}{\kern0pt}\isaconst{sri{\isacharunderscore}{\kern0pt}tab{\isachardot}{\kern0pt}sgf{\isacharunderscore}{\kern0pt}gfix}\ \isavar{E}\ \isavar{ar}{\isacharparenright}{\kern0pt}\ {\isacharparenleft}{\kern0pt}{\isasymlambda}{\isacharunderscore}{\kern0pt}\ {\isacharunderscore}{\kern0pt}{\isachardot}{\kern0pt}\ {\isacharbrackleft}{\kern0pt}{\isacharbrackright}{\kern0pt}{\isacharparenright}{\kern0pt}{\isacharparenright}{\kern0pt}\ {\isasymemptyset}\ {\isacharparenleft}{\kern0pt}\isactrlbold {\isadigit{0}}\ \isactrlbold {\isacharequal}{\kern0pt}\ \isactrlbold n{\isadigit{1}}{\isacharparenright}{\kern0pt}{\isasymrbrakk}\ {\isasymLongrightarrow}\ {\isasymnot}\ \isaconst{prf{\isacharunderscore}{\kern0pt}derives{\isachardot}{\kern0pt}entails}\ {\isacharparenleft}{\kern0pt}\isaconst{sri{\isacharunderscore}{\kern0pt}host{\isachardot}{\kern0pt}sri{\isacharunderscore}{\kern0pt}derives}\ \isavar{E}\ \isavar{ar}\ \isavar{ante}\ {\isacharparenleft}{\kern0pt}\isaconst{sri{\isacharunderscore}{\kern0pt}tab{\isachardot}{\kern0pt}sgf{\isacharunderscore}{\kern0pt}gfix}\ \isavar{E}\ \isavar{ar}{\isacharparenright}{\kern0pt}\ {\isacharparenleft}{\kern0pt}{\isasymlambda}{\isacharunderscore}{\kern0pt}\ {\isacharunderscore}{\kern0pt}{\isachardot}{\kern0pt}\ {\isacharbrackleft}{\kern0pt}{\isacharbrackright}{\kern0pt}{\isacharparenright}{\kern0pt}{\isacharparenright}{\kern0pt}\ {\isasymemptyset}\ {\isacharparenleft}{\kern0pt}\isactrlbold A\ \isactrlbold {\isasymcdot}\ {\isacharparenleft}{\kern0pt}\isactrlbold {\isasymlambda}{\isacharparenleft}{\kern0pt}\isactrlbold {\isasymnot}\isaconst{iChkD}\ {\isacharparenleft}{\kern0pt}\isaconst{drvChkIdxG}\ {\isacharparenleft}{\kern0pt}\isaconst{hostL}\ \isavar{Mi}\ \isavar{Ar}\ \isavar{Tm}\ {\isacharparenleft}{\kern0pt}\isaconst{hostLx}\ \isavar{Mi}\ {\isacharparenleft}{\kern0pt}\isaconst{chkGfixXIdx}\ {\isacharparenleft}{\kern0pt}\isaconst{miG}\ \isavar{Mi}{\isacharparenright}{\kern0pt}\ \isavar{Ar}\ {\isacharparenleft}{\kern0pt}\isaconst{wftXdIdx}\ {\isacharparenleft}{\kern0pt}\isaconst{miG}\ \isavar{Mi}{\isacharparenright}{\kern0pt}{\isacharparenright}{\kern0pt}{\isacharparenright}{\kern0pt}{\isacharparenright}{\kern0pt}{\isacharparenright}{\kern0pt}{\isacharparenright}{\kern0pt}\ \isactrlbold v\isactrlsub {\isadigit{0}}\ \isaconst{cEq{\isadigit{0}}{\isadigit{1}}}{\isacharparenright}{\kern0pt}{\isacharparenright}{\kern0pt}{\isacharparenright}{\kern0pt}}%
}%
\SNIP{SIGA-Paper-Statements:context:rga+43-0}{%
\isakeywordONE{context}\isamarkupfalse%
\ rga%
}%
\SNIP{SIGA-Paper-Statements:thm:sri-sound-noX-0}{%
\isakeywordONE{thm}\isamarkupfalse%
\ sri{\isacharunderscore}{\kern0pt}sound{\isacharunderscore}{\kern0pt}noX%
\isanewline%
}%
\SNIP{SIGA-Paper-Statements:thm:sri-sound-noX-1}{%
\isa{{\isasymlbrakk}\isaconst{sri{\isacharunderscore}{\kern0pt}tab}\ \isavar{slt}\ \isavar{sR}\ \isavar{E}\ \isavar{ar}\ \isavar{lv}\ \isavar{ante}{\isacharsemicolon}{\kern0pt}\ \isaconst{sri{\isacharunderscore}{\kern0pt}ordv}\ \isavar{slt}\ \isavar{sR}{\isasymrbrakk}\ {\isasymLongrightarrow}\ \isaconst{sri{\isacharunderscore}{\kern0pt}sound}\ \isavar{slt}\ \isavar{sR}\ \isavar{E}\ \isavar{ar}\ \isavar{lv}\ \isavar{ante}\ \isaconst{sri{\isacharunderscore}{\kern0pt}noX}}%
}%
\SNIP{SIGA-Paper-Statements:thm:sri-gd-ok-0}{%
\isakeywordONE{thm}\isamarkupfalse%
\ sri{\isacharunderscore}{\kern0pt}gd{\isacharunderscore}{\kern0pt}ok%
\isanewline%
}%
\SNIP{SIGA-Paper-Statements:thm:sri-gd-ok-1}{%
\isa{\isaconst{sri{\isacharunderscore}{\kern0pt}ok}\ \isavar{E}\ {\isacharparenleft}{\kern0pt}{\isasymlambda}\isabound{j}{\isachardot}{\kern0pt}\ \isavar{rk}\ \isabound{j}\ {\isacharless}{\kern0pt}\ \isavar{r{\isadigit{0}}{\isachardot}{\kern0pt}{\isadigit{0}}}{\isacharparenright}{\kern0pt}\ \isavar{t}\ {\isasymLongrightarrow}\ \isaconst{sri{\isacharunderscore}{\kern0pt}gd}\ \isavar{slt}\ \isavar{sR}\ \isavar{E}\ \isavar{rk}\ \isavar{ar}\ \isavar{r{\isadigit{0}}{\isachardot}{\kern0pt}{\isadigit{0}}}\ \isavar{{\isasymbeta}}\ \isavar{N}\ \isavar{M}\ \isavar{t}}%
}%
\SNIP{SIGA-Paper-Statements:thm:sri-host-scanI-0}{%
\isakeywordONE{thm}\isamarkupfalse%
\ sri{\isacharunderscore}{\kern0pt}host{\isacharunderscore}{\kern0pt}scanI%
\isanewline%
}%
\SNIP{SIGA-Paper-Statements:thm:sri-host-scanI-1}{%
\isa{{\isasymlbrakk}\isaconst{sri{\isacharunderscore}{\kern0pt}ord}\ \isavar{sR}{\isacharsemicolon}{\kern0pt}\ {\isasymAnd}\isabound{k}{\isachardot}{\kern0pt}\ \isabound{k}\ {\isasymin}\ \isavar{E}\ {\isasymLongrightarrow}\ {\isadigit{1}}{\isadigit{0}}\ {\isasymle}\ \isabound{k}{\isacharsemicolon}{\kern0pt}\ {\isasymAnd}\isabound{k}\ \isabound{ts}\ \isabound{{\isasymsigma}}{\isachardot}{\kern0pt}\ {\isasymlbrakk}\isabound{k}\ {\isasymin}\ \isavar{E}{\isacharsemicolon}{\kern0pt}\ \isaconst{length}\ \isabound{ts}\ {\isacharequal}{\kern0pt}\ \isavar{ar}\ \isabound{k}{\isasymrbrakk}\ {\isasymLongrightarrow}\ \isabound{{\isasymsigma}}\ {\isasymdownharpoonleft}\ \isavar{ante}\ \isabound{k}\ \isabound{ts}\ {\isacharequal}{\kern0pt}\ \isavar{ante}\ \isabound{k}\ {\isacharparenleft}{\kern0pt}\isaconst{map}\ {\isacharparenleft}{\kern0pt}{\isacharparenleft}{\kern0pt}{\isasymdownharpoonleft}{\isacharparenright}{\kern0pt}\ \isabound{{\isasymsigma}}{\isacharparenright}{\kern0pt}\ \isabound{ts}{\isacharparenright}{\kern0pt}{\isacharsemicolon}{\kern0pt}\ {\isasymAnd}\isabound{k}\ \isabound{ts}{\isachardot}{\kern0pt}\ {\isasymlbrakk}\isabound{k}\ {\isasymin}\ \isavar{E}{\isacharsemicolon}{\kern0pt}\ \isaconst{length}\ \isabound{ts}\ {\isacharequal}{\kern0pt}\ \isavar{ar}\ \isabound{k}{\isacharsemicolon}{\kern0pt}\ {\isasymforall}\isabound{t}{\isasymin}\isaconst{set}\ \isabound{ts}{\isachardot}{\kern0pt}\ \isaconst{wftx}\ \isavar{E}\ \isabound{t}{\isasymrbrakk}\ {\isasymLongrightarrow}\ \isaconst{wftx}\ \isavar{E}\ {\isacharparenleft}{\kern0pt}\isavar{ante}\ \isabound{k}\ \isabound{ts}{\isacharparenright}{\kern0pt}{\isacharsemicolon}{\kern0pt}\ {\isasymAnd}\isabound{k}\ \isabound{ts}{\isachardot}{\kern0pt}\ {\isasymlbrakk}\isabound{k}\ {\isasymin}\ \isavar{E}{\isacharsemicolon}{\kern0pt}\ \isaconst{length}\ \isabound{ts}\ {\isacharequal}{\kern0pt}\ \isavar{ar}\ \isabound{k}{\isacharsemicolon}{\kern0pt}\ {\isasymforall}\isabound{t}{\isasymin}\isaconst{set}\ \isabound{ts}{\isachardot}{\kern0pt}\ \isaconst{sri{\isacharunderscore}{\kern0pt}ok}\ \isavar{E}\ {\isacharparenleft}{\kern0pt}{\isasymlambda}\isabound{j}{\isachardot}{\kern0pt}\ \isavar{lv}\ \isabound{j}\ {\isacharless}{\kern0pt}\ \isavar{lv}\ \isabound{k}{\isacharparenright}{\kern0pt}\ \isabound{t}{\isasymrbrakk}\ {\isasymLongrightarrow}\ \isaconst{sri{\isacharunderscore}{\kern0pt}ok}\ \isavar{E}\ {\isacharparenleft}{\kern0pt}{\isasymlambda}\isabound{j}{\isachardot}{\kern0pt}\ \isavar{lv}\ \isabound{j}\ {\isacharless}{\kern0pt}\ \isavar{lv}\ \isabound{k}{\isacharparenright}{\kern0pt}\ {\isacharparenleft}{\kern0pt}\isavar{ante}\ \isabound{k}\ \isabound{ts}{\isacharparenright}{\kern0pt}{\isacharsemicolon}{\kern0pt}\ {\isasymAnd}\isabound{P}\ \isabound{P{\isacharprime}{\kern0pt}}\ \isabound{{\isasymGamma}}\ \isabound{c}{\isachardot}{\kern0pt}\ {\isasymlbrakk}\isaconst{set}\ \isabound{P}\ {\isasymsubseteq}\ \isaconst{set}\ \isabound{P{\isacharprime}{\kern0pt}}{\isacharsemicolon}{\kern0pt}\ \isavar{X}\ \isabound{P}\ \isabound{{\isasymGamma}}\ \isabound{c}{\isasymrbrakk}\ {\isasymLongrightarrow}\ \isavar{X}\ \isabound{P{\isacharprime}{\kern0pt}}\ \isabound{{\isasymGamma}}\ \isabound{c}{\isacharsemicolon}{\kern0pt}\ {\isasymAnd}\isabound{P}\ \isabound{{\isasymGamma}}\ \isabound{c}{\isachardot}{\kern0pt}\ {\isasymlbrakk}{\isasymAnd}\isabound{{\isasymGamma}{\isacharprime}{\kern0pt}}\ \isabound{c{\isacharprime}{\kern0pt}}{\isachardot}{\kern0pt}\ \isabound{P}\ {\isasymC}{\isasymlbrakk}\isabound{{\isasymGamma}{\isacharprime}{\kern0pt}}\ {\isasymturnstile}\ \isabound{c{\isacharprime}{\kern0pt}}{\isasymrbrakk}\ {\isasymLongrightarrow}\ \isaconst{wftx}\ \isavar{E}\ \isabound{c{\isacharprime}{\kern0pt}}{\isacharsemicolon}{\kern0pt}\ \isavar{X}\ \isabound{P}\ \isabound{{\isasymGamma}}\ \isabound{c}{\isasymrbrakk}\ {\isasymLongrightarrow}\ \isaconst{wftx}\ \isavar{E}\ \isabound{c}{\isasymrbrakk}\ {\isasymLongrightarrow}\ \isaconst{sri{\isacharunderscore}{\kern0pt}host}\ \isavar{slt}\ \isavar{sR}\ \isavar{E}\ \isavar{ar}\ \isavar{lv}\ \isavar{ante}\ \isavar{X}}%
}%
\SNIP{SIGA-Paper-Statements:context:sri-sound+3-0}{%
\isakeywordONE{context}\isamarkupfalse%
\ sri{\isacharunderscore}{\kern0pt}sound%
}%
\SNIP{SIGA-Paper-Statements:thm:sri-consistent-0}{%
\isakeywordONE{thm}\isamarkupfalse%
\ sri{\isacharunderscore}{\kern0pt}consistent%
\isanewline%
}%
\SNIP{SIGA-Paper-Statements:thm:sri-consistent-1}{%
\isa{{\isasymnot}\ {\isasymemptyset}\ {\isasymturnstile}\ \isactrlbold {\isadigit{0}}\ \isactrlbold {\isacharequal}{\kern0pt}\ \isactrlbold n{\isadigit{1}}}%
}%
\SNIP{SIGA-Paper-Statements:thm:sri-provable-true-0}{%
\isakeywordONE{thm}\isamarkupfalse%
\ sri{\isacharunderscore}{\kern0pt}provable{\isacharunderscore}{\kern0pt}true%
\isanewline%
}%
\SNIP{SIGA-Paper-Statements:thm:sri-provable-true-1}{%
\isa{{\isasymemptyset}\ {\isasymturnstile}\ \isavar{c}\ {\isasymLongrightarrow}\ {\isasymexists}\isabound{s}{\isachardot}{\kern0pt}\ \isaconst{rkT}\ \isabound{s}\ \isavar{c}\ {\isasymlbrace}\isaconst{True}{\isasymrbrace}}%
}%
\SNIP{SIGA-Paper-Statements:context:sri-host0+4-0}{%
\isakeywordONE{context}\isamarkupfalse%
\ sri{\isacharunderscore}{\kern0pt}host{\isadigit{0}}%
}%
\SNIP{SIGA-Paper-Statements:thm:sri-ir-I-0}{%
\isakeywordONE{thm}\isamarkupfalse%
\ sri{\isacharunderscore}{\kern0pt}ir{\isacharunderscore}{\kern0pt}I%
\isanewline%
}%
\SNIP{SIGA-Paper-Statements:thm:sri-ir-I-1}{%
\isa{{\isasymlbrakk}\isavar{k}\ {\isasymin}\ \isafree{E}{\isacharsemicolon}{\kern0pt}\ \isaconst{length}\ \isavar{ts}\ {\isacharequal}{\kern0pt}\ \isafree{ar}\ \isavar{k}{\isacharsemicolon}{\kern0pt}\ {\isasymforall}\isabound{t}{\isasymin}\isaconst{set}\ \isavar{ts}{\isachardot}{\kern0pt}\ \isavar{{\isasymGamma}}\ {\isasymturnstile}\ \isabound{t}\ \isactrlbold N{\isacharsemicolon}{\kern0pt}\ \isafree{ante}\ \isavar{k}\ \isavar{ts}\ {\isasymtriangleright}\ \isavar{{\isasymGamma}}\ {\isasymturnstile}\ \isavar{b}{\isasymrbrakk}\ {\isasymLongrightarrow}\ \isavar{{\isasymGamma}}\ {\isasymturnstile}\ \isaconst{sri{\isacharunderscore}{\kern0pt}F}\ \isavar{k}\ \isavar{ts}\ \isavar{b}}%
}%
\SNIP{SIGA-Paper-Statements:context:rga+44-0}{%
\isakeywordONE{context}\isamarkupfalse%
\ rga%
}%
\SNIP{SIGA-Paper-Statements:thm:sri-host-empty-0}{%
\isakeywordONE{thm}\isamarkupfalse%
\ sri{\isacharunderscore}{\kern0pt}host{\isacharunderscore}{\kern0pt}empty%
\isanewline%
}%
\SNIP{SIGA-Paper-Statements:thm:sri-host-empty-1}{%
\isa{\isaconst{sri{\isacharunderscore}{\kern0pt}host}\ \isaconst{sri{\isacharunderscore}{\kern0pt}nlt}\ \isaconst{sri{\isacharunderscore}{\kern0pt}nR}\ {\isacharbraceleft}{\kern0pt}{\isacharbraceright}{\kern0pt}\ \isavar{ar}\ \isavar{lv}\ \isavar{ante}\ \isaconst{sri{\isacharunderscore}{\kern0pt}noX}}%
}%
\SNIP{SIGA-Paper-Statements:thm:sgd-tab-re-0}{%
\isakeywordONE{thm}\isamarkupfalse%
\ sgd{\isacharunderscore}{\kern0pt}tab{\isacharunderscore}{\kern0pt}re%
\isanewline%
}%
\SNIP{SIGA-Paper-Statements:thm:sgd-tab-re-1}{%
\isa{{\isasymlbrakk}\isaconst{sri{\isacharunderscore}{\kern0pt}ord}\ \isavar{sR}{\isacharsemicolon}{\kern0pt}\ \isaconst{n{\isadigit{2}}pr}\ {\isacharparenleft}{\kern0pt}{\isasymlambda}\isabound{x}\ \isabound{y}{\isachardot}{\kern0pt}\ {\isasymlbrace}\isabound{x}\ {\isasymin}\ \isavar{A}{\isasymrbrace}{\isacharparenright}{\kern0pt}{\isacharsemicolon}{\kern0pt}\ \isaconst{n{\isadigit{2}}pr}\ {\isacharparenleft}{\kern0pt}{\isasymlambda}\isabound{x}\ \isabound{y}{\isachardot}{\kern0pt}\ {\isasymlbrace}\isavar{sR}\ \isabound{x}{\isasymrbrace}{\isacharparenright}{\kern0pt}{\isasymrbrakk}\ {\isasymLongrightarrow}\ \isaconst{sri{\isacharunderscore}{\kern0pt}tab{\isacharunderscore}{\kern0pt}re}\ \isavar{slt}\ \isavar{sR}\ \isaconst{sc{\isacharunderscore}{\kern0pt}E}\ \isaconst{sc{\isacharunderscore}{\kern0pt}ar}\ \isaconst{sc{\isacharunderscore}{\kern0pt}rk}\ {\isacharparenleft}{\kern0pt}\isaconst{sc{\isacharunderscore}{\kern0pt}ante}\ \isavar{A}\ \isavar{sR}{\isacharparenright}{\kern0pt}\ {\isacharparenleft}{\kern0pt}{\isasymlambda}\isabound{x}\ \isabound{y}{\isachardot}{\kern0pt}\ \isaconst{sc{\isacharunderscore}{\kern0pt}ar}\ \isabound{x}{\isacharparenright}{\kern0pt}\ {\isacharparenleft}{\kern0pt}{\isasymlambda}\isabound{x}\ \isabound{y}{\isachardot}{\kern0pt}\ {\isasymlbrace}\isaconst{sc{\isacharunderscore}{\kern0pt}ante}\ \isavar{A}\ \isavar{sR}\ \isabound{x}\ {\isacharparenleft}{\kern0pt}\isaconst{decode}\ \isabound{y}{\isacharparenright}{\kern0pt}{\isasymrbrace}{\isacharparenright}{\kern0pt}}%
}%
\SNIP{SIGA-Paper-Statements:thm:sgd-P0-tab-rev-0}{%
\isakeywordONE{thm}\isamarkupfalse%
\ sgd{\isacharunderscore}{\kern0pt}P{\isadigit{0}}{\isacharunderscore}{\kern0pt}tab{\isacharunderscore}{\kern0pt}rev%
\isanewline%
}%
\SNIP{SIGA-Paper-Statements:thm:sgd-P0-tab-rev-1}{%
\isa{\isaconst{sri{\isacharunderscore}{\kern0pt}tab{\isacharunderscore}{\kern0pt}rev}\ {\isacharparenleft}{\kern0pt}\isaconst{fst}\ \isaconst{sc{\isacharunderscore}{\kern0pt}P{\isadigit{0}}}{\isacharparenright}{\kern0pt}\ {\isacharparenleft}{\kern0pt}\isaconst{snd}\ \isaconst{sc{\isacharunderscore}{\kern0pt}P{\isadigit{0}}}{\isacharparenright}{\kern0pt}\ \isaconst{sc{\isacharunderscore}{\kern0pt}E}\ \isaconst{sc{\isacharunderscore}{\kern0pt}ar}\ \isaconst{sc{\isacharunderscore}{\kern0pt}rk}\ {\isacharparenleft}{\kern0pt}\isaconst{sc{\isacharunderscore}{\kern0pt}ante}\ \isaconst{sc{\isacharunderscore}{\kern0pt}A{\isadigit{0}}}\ {\isacharparenleft}{\kern0pt}\isaconst{snd}\ \isaconst{sc{\isacharunderscore}{\kern0pt}P{\isadigit{0}}}{\isacharparenright}{\kern0pt}{\isacharparenright}{\kern0pt}\ {\isacharparenleft}{\kern0pt}{\isasymlambda}\isabound{x}\ \isabound{y}{\isachardot}{\kern0pt}\ \isaconst{sc{\isacharunderscore}{\kern0pt}ar}\ \isabound{x}{\isacharparenright}{\kern0pt}\ {\isacharparenleft}{\kern0pt}{\isasymlambda}\isabound{x}\ \isabound{y}{\isachardot}{\kern0pt}\ {\isasymlbrace}\isaconst{sc{\isacharunderscore}{\kern0pt}ante}\ \isaconst{sc{\isacharunderscore}{\kern0pt}A{\isadigit{0}}}\ {\isacharparenleft}{\kern0pt}\isaconst{snd}\ \isaconst{sc{\isacharunderscore}{\kern0pt}P{\isadigit{0}}}{\isacharparenright}{\kern0pt}\ \isabound{x}\ {\isacharparenleft}{\kern0pt}\isaconst{decode}\ \isabound{y}{\isacharparenright}{\kern0pt}{\isasymrbrace}{\isacharparenright}{\kern0pt}}%
}%
\SNIP{SIGA-Paper-Statements:thm:cert-sem-gap-0}{%
\isakeywordONE{thm}\isamarkupfalse%
\ cert{\isacharunderscore}{\kern0pt}sem{\isacharunderscore}{\kern0pt}gap%
\isanewline%
}%
\SNIP{SIGA-Paper-Statements:thm:cert-sem-gap-1}{%
\isa{{\isasymlbrakk}{\isasymAnd}\isabound{w}{\isachardot}{\kern0pt}\ \isavar{Tr}\ {\isacharparenleft}{\kern0pt}\isactrlbold A\ \isactrlbold {\isasymcdot}\ \isabound{w}{\isacharparenright}{\kern0pt}\ {\isasymLongrightarrow}\ \isavar{Cert}\ \isabound{w}{\isacharsemicolon}{\kern0pt}\ {\isasymAnd}\isabound{w}{\isachardot}{\kern0pt}\ \isavar{Fa}\ {\isacharparenleft}{\kern0pt}\isactrlbold A\ \isactrlbold {\isasymcdot}\ \isabound{w}{\isacharparenright}{\kern0pt}\ {\isasymLongrightarrow}\ {\isasymexists}\isabound{n}{\isachardot}{\kern0pt}\ \isavar{Fa}\ {\isacharparenleft}{\kern0pt}\isabound{w}\ \isactrlbold {\isasymcdot}\ {\isacharparenleft}{\kern0pt}\isactrlbold n\isabound{n}{\isacharparenright}{\kern0pt}{\isacharparenright}{\kern0pt}{\isacharsemicolon}{\kern0pt}\ {\isasymAnd}\isabound{x}\ \isabound{n}{\isachardot}{\kern0pt}\ \isavar{Fa}\ {\isacharparenleft}{\kern0pt}\isavar{u}\ \isabound{x}\ \isactrlbold {\isasymcdot}\ {\isacharparenleft}{\kern0pt}\isactrlbold n\isabound{n}{\isacharparenright}{\kern0pt}{\isacharparenright}{\kern0pt}\ {\isasymLongrightarrow}\ \isabound{x}\ {\isasymnotin}\ \isavar{NH}{\isacharsemicolon}{\kern0pt}\ {\isasymAnd}\isabound{x}{\isachardot}{\kern0pt}\ \isavar{Cert}\ {\isacharparenleft}{\kern0pt}\isavar{u}\ \isabound{x}{\isacharparenright}{\kern0pt}\ {\isasymLongrightarrow}\ \isavar{D}\ \isabound{x}{\isacharsemicolon}{\kern0pt}\ {\isasymAnd}\isabound{x}{\isachardot}{\kern0pt}\ \isavar{D}\ \isabound{x}\ {\isasymLongrightarrow}\ \isabound{x}\ {\isasymin}\ \isavar{NH}{\isacharsemicolon}{\kern0pt}\ \isaconst{renp}\ \isavar{D}{\isacharsemicolon}{\kern0pt}\ {\isasymnot}\ \isaconst{rens}\ \isavar{NH}{\isasymrbrakk}\ {\isasymLongrightarrow}\ {\isasymexists}\isabound{x}{\isachardot}{\kern0pt}\ \isabound{x}\ {\isasymin}\ \isavar{NH}\ {\isasymand}\ {\isasymnot}\ \isavar{Tr}\ {\isacharparenleft}{\kern0pt}\isactrlbold A\ \isactrlbold {\isasymcdot}\ \isavar{u}\ \isabound{x}{\isacharparenright}{\kern0pt}\ {\isasymand}\ {\isasymnot}\ \isavar{Fa}\ {\isacharparenleft}{\kern0pt}\isactrlbold A\ \isactrlbold {\isasymcdot}\ \isavar{u}\ \isabound{x}{\isacharparenright}{\kern0pt}}%
}%
\SNIP{SIGA-Paper-Statements:thm:sri-tab-lvI-0}{%
\isakeywordONE{thm}\isamarkupfalse%
\ sri{\isacharunderscore}{\kern0pt}tab{\isacharunderscore}{\kern0pt}lvI%
\isanewline%
}%
\SNIP{SIGA-Paper-Statements:thm:sri-tab-lvI-1}{%
\isa{{\isasymlbrakk}\isaconst{sri{\isacharunderscore}{\kern0pt}ord}\ \isavar{sR}{\isacharsemicolon}{\kern0pt}\ {\isasymAnd}\isabound{k}{\isachardot}{\kern0pt}\ \isabound{k}\ {\isasymin}\ \isavar{E}\ {\isasymLongrightarrow}\ {\isadigit{1}}{\isadigit{0}}\ {\isasymle}\ \isabound{k}{\isacharsemicolon}{\kern0pt}\ {\isasymAnd}\isabound{k}\ \isabound{ts}\ \isabound{{\isasymsigma}}{\isachardot}{\kern0pt}\ {\isasymlbrakk}\isabound{k}\ {\isasymin}\ \isavar{E}{\isacharsemicolon}{\kern0pt}\ \isaconst{length}\ \isabound{ts}\ {\isacharequal}{\kern0pt}\ \isavar{ar}\ \isabound{k}{\isasymrbrakk}\ {\isasymLongrightarrow}\ \isabound{{\isasymsigma}}\ {\isasymdownharpoonleft}\ \isavar{ante}\ \isabound{k}\ \isabound{ts}\ {\isacharequal}{\kern0pt}\ \isavar{ante}\ \isabound{k}\ {\isacharparenleft}{\kern0pt}\isaconst{map}\ {\isacharparenleft}{\kern0pt}{\isacharparenleft}{\kern0pt}{\isasymdownharpoonleft}{\isacharparenright}{\kern0pt}\ \isabound{{\isasymsigma}}{\isacharparenright}{\kern0pt}\ \isabound{ts}{\isacharparenright}{\kern0pt}{\isacharsemicolon}{\kern0pt}\ {\isasymAnd}\isabound{k}\ \isabound{ts}{\isachardot}{\kern0pt}\ {\isasymlbrakk}\isabound{k}\ {\isasymin}\ \isavar{E}{\isacharsemicolon}{\kern0pt}\ \isaconst{length}\ \isabound{ts}\ {\isacharequal}{\kern0pt}\ \isavar{ar}\ \isabound{k}{\isacharsemicolon}{\kern0pt}\ {\isasymforall}\isabound{t}{\isasymin}\isaconst{set}\ \isabound{ts}{\isachardot}{\kern0pt}\ \isaconst{wftx}\ \isavar{E}\ \isabound{t}{\isasymrbrakk}\ {\isasymLongrightarrow}\ \isaconst{wftx}\ \isavar{E}\ {\isacharparenleft}{\kern0pt}\isavar{ante}\ \isabound{k}\ \isabound{ts}{\isacharparenright}{\kern0pt}{\isacharsemicolon}{\kern0pt}\ {\isasymAnd}\isabound{k}\ \isabound{ts}{\isachardot}{\kern0pt}\ {\isasymlbrakk}\isabound{k}\ {\isasymin}\ \isavar{E}{\isacharsemicolon}{\kern0pt}\ \isaconst{length}\ \isabound{ts}\ {\isacharequal}{\kern0pt}\ \isavar{ar}\ \isabound{k}{\isacharsemicolon}{\kern0pt}\ {\isasymforall}\isabound{t}{\isasymin}\isaconst{set}\ \isabound{ts}{\isachardot}{\kern0pt}\ \isaconst{sri{\isacharunderscore}{\kern0pt}ok}\ \isavar{E}\ {\isacharparenleft}{\kern0pt}{\isasymlambda}\isabound{j}{\isachardot}{\kern0pt}\ \isavar{lv}\ \isabound{j}\ {\isacharless}{\kern0pt}\ \isavar{lv}\ \isabound{k}{\isacharparenright}{\kern0pt}\ \isabound{t}{\isasymrbrakk}\ {\isasymLongrightarrow}\ \isaconst{sri{\isacharunderscore}{\kern0pt}ok}\ \isavar{E}\ {\isacharparenleft}{\kern0pt}{\isasymlambda}\isabound{j}{\isachardot}{\kern0pt}\ \isavar{lv}\ \isabound{j}\ {\isacharless}{\kern0pt}\ \isavar{lv}\ \isabound{k}{\isacharparenright}{\kern0pt}\ {\isacharparenleft}{\kern0pt}\isavar{ante}\ \isabound{k}\ \isabound{ts}{\isacharparenright}{\kern0pt}{\isasymrbrakk}\ {\isasymLongrightarrow}\ \isaconst{sri{\isacharunderscore}{\kern0pt}tab{\isacharunderscore}{\kern0pt}lv}\ \isavar{slt}\ \isavar{sR}\ \isavar{E}\ \isavar{ar}\ \isavar{lv}\ \isavar{ante}}%
}%
\SNIP{SIGA-Paper-Statements:context:sri-host+9-0}{%
\isakeywordONE{context}\isamarkupfalse%
\ sri{\isacharunderscore}{\kern0pt}host%
}%
\SNIP{SIGA-Paper-Statements:thm:sri-empty-derives-0}{%
\isakeywordONE{thm}\isamarkupfalse%
\ sri{\isacharunderscore}{\kern0pt}empty{\isacharunderscore}{\kern0pt}derives%
\isanewline%
}%
\SNIP{SIGA-Paper-Statements:thm:sri-empty-derives-1}{%
\isa{{\isasymlbrakk}\isafree{E}\ {\isacharequal}{\kern0pt}\ {\isacharbraceleft}{\kern0pt}{\isacharbraceright}{\kern0pt}{\isacharsemicolon}{\kern0pt}\ {\isasymAnd}\isabound{P}\ \isabound{{\isasymGamma}}\ \isabound{c}{\isachardot}{\kern0pt}\ {\isasymnot}\ \isafree{X}\ \isabound{P}\ \isabound{{\isasymGamma}}\ \isabound{c}{\isasymrbrakk}\ {\isasymLongrightarrow}\ \isaconst{sri{\isacharunderscore}{\kern0pt}derives}\ {\isacharequal}{\kern0pt}\ \isaconst{derives}}%
}%
\SNIP{SIGA-Paper-Statements:thm:sgv-gcalc-0}{%
\isakeywordONE{thm}\isamarkupfalse%
\ sgv{\isacharunderscore}{\kern0pt}gcalc%
\isanewline%
}%
\SNIP{SIGA-Paper-Statements:thm:sgv-gcalc-1}{%
\isa{\isaconst{gcalc}\ \isaconst{sgv{\isacharunderscore}{\kern0pt}entR}}%
}%
\SNIP{SIGA-Paper-Statements:context:sgf-host+5-0}{%
\isakeywordONE{context}\isamarkupfalse%
\ sgf{\isacharunderscore}{\kern0pt}host%
}%
\SNIP{SIGA-Paper-Statements:thm:sgv-e0-pos-0}{%
\isakeywordONE{thm}\isamarkupfalse%
\ sgv{\isacharunderscore}{\kern0pt}e{\isadigit{0}}{\isacharunderscore}{\kern0pt}pos%
\isanewline%
}%
\SNIP{SIGA-Paper-Statements:thm:sgv-e0-pos-1}{%
\isa{{\isasymlbrakk}\isafree{E}\ {\isacharequal}{\kern0pt}\ {\isacharbraceleft}{\kern0pt}{\isacharbraceright}{\kern0pt}{\isacharsemicolon}{\kern0pt}\ \isaconst{sgf{\isacharunderscore}{\kern0pt}pos}\ \isavar{k}\ \isavar{t}{\isasymrbrakk}\ {\isasymLongrightarrow}\ \isaconst{sgf{\isacharunderscore}{\kern0pt}iga{\isacharunderscore}{\kern0pt}pos}\ \isavar{k}\ \isavar{t}\isasep\isanewline
}%
\SNIP{SIGA-Paper-Statements:thm:sgv-e0-pos-2}{%
{\isasymlbrakk}\isafree{E}\ {\isacharequal}{\kern0pt}\ {\isacharbraceleft}{\kern0pt}{\isacharbraceright}{\kern0pt}{\isacharsemicolon}{\kern0pt}\ \isaconst{sgf{\isacharunderscore}{\kern0pt}neg}\ \isavar{k}\ \isavar{t}{\isasymrbrakk}\ {\isasymLongrightarrow}\ \isaconst{sgf{\isacharunderscore}{\kern0pt}iga{\isacharunderscore}{\kern0pt}neg}\ \isavar{k}\ \isavar{t}}%
}%
\SNIP{SIGA-Paper-Statements:thm:sgv-e0-step-gi-0}{%
\isakeywordONE{thm}\isamarkupfalse%
\ sgv{\isacharunderscore}{\kern0pt}e{\isadigit{0}}{\isacharunderscore}{\kern0pt}step{\isacharunderscore}{\kern0pt}gi%
\isanewline%
}%
\SNIP{SIGA-Paper-Statements:thm:sgv-e0-step-gi-1}{%
\isa{{\isasymlbrakk}\isafree{E}\ {\isacharequal}{\kern0pt}\ {\isacharbraceleft}{\kern0pt}{\isacharbraceright}{\kern0pt}{\isacharsemicolon}{\kern0pt}\ \isaconst{sri{\isacharunderscore}{\kern0pt}derives}\ \isavar{P}\ \isavar{{\isasymGamma}}\ \isavar{c}{\isasymrbrakk}\ {\isasymLongrightarrow}\ \isaconst{gi{\isachardot}{\kern0pt}derives}\ \isavar{P}\ \isavar{{\isasymGamma}}\ \isavar{c}}%
}%
\SNIP{SIGA-Paper-Statements:thm:sgv-e0-step-rev-0}{%
\isakeywordONE{thm}\isamarkupfalse%
\ sgv{\isacharunderscore}{\kern0pt}e{\isadigit{0}}{\isacharunderscore}{\kern0pt}step{\isacharunderscore}{\kern0pt}rev%
\isanewline%
}%
\SNIP{SIGA-Paper-Statements:thm:sgv-e0-step-rev-1}{%
\isa{\isaconst{gi{\isachardot}{\kern0pt}derives}\ \isavar{P}\ \isavar{{\isasymGamma}}\ \isavar{c}\ {\isasymLongrightarrow}\ \isaconst{sri{\isacharunderscore}{\kern0pt}derives}\ \isavar{P}\ \isavar{{\isasymGamma}}\ \isavar{c}}%
}%
\SNIP{SIGA-Paper-Statements:thm:sgf-ir-gfix-0}{%
\isakeywordONE{thm}\isamarkupfalse%
\ sgf{\isacharunderscore}{\kern0pt}ir{\isacharunderscore}{\kern0pt}gfix%
\isanewline%
}%
\SNIP{SIGA-Paper-Statements:thm:sgf-ir-gfix-1}{%
\isa{{\isasymlbrakk}\isaconst{sgf{\isacharunderscore}{\kern0pt}pos}\ {\isadigit{1}}\ \isavar{{\isasymPhi}}{\isacharsemicolon}{\kern0pt}\ \isavar{{\isasymGamma}}\ {\isasymturnstile}\ \isaconst{sgf{\isacharunderscore}{\kern0pt}Gfix}\ \isavar{{\isasymPhi}}\ \isactrlbold {\isasymcdot}\ \isavar{x}{\isacharsemicolon}{\kern0pt}\ \isaconst{trmVar}\ \isavar{i}\ \isactrlbold N\ {\isasymtriangleright}\ \isaconst{bsub}\ {\isacharparenleft}{\kern0pt}\isaconst{trmVar}\ \isavar{i}{\isacharparenright}{\kern0pt}\ {\isacharparenleft}{\kern0pt}\isaconst{sgf{\isacharunderscore}{\kern0pt}asub}\ {\isacharparenleft}{\kern0pt}\isactrlbold {\isasymlambda}\isavar{c}{\isacharparenright}{\kern0pt}\ \isavar{{\isasymPhi}}{\isacharparenright}{\kern0pt}\ {\isasymtriangleright}\ \isavar{{\isasymGamma}}\ {\isasymturnstile}\ \isaconst{bsub}\ {\isacharparenleft}{\kern0pt}\isaconst{trmVar}\ \isavar{i}{\isacharparenright}{\kern0pt}\ \isavar{c}{\isacharsemicolon}{\kern0pt}\ \isavar{{\isasymGamma}}\ {\isasymturnstile}\ \isavar{x}\ \isactrlbold N{\isacharsemicolon}{\kern0pt}\ \isaconst{wftx}\ \isafree{E}\ \isavar{{\isasymPhi}}{\isacharsemicolon}{\kern0pt}\ \isaconst{wftx}\ \isafree{E}\ \isavar{c}{\isacharsemicolon}{\kern0pt}\ {\isasymnot}\ \isaconst{free}\ \isavar{i}\ \isavar{{\isasymGamma}}{\isacharsemicolon}{\kern0pt}\ {\isasymnot}\ \isaconst{free}\ \isavar{i}\ {\isacharparenleft}{\kern0pt}\isactrlbold {\isasymlambda}\isavar{c}{\isacharparenright}{\kern0pt}{\isacharsemicolon}{\kern0pt}\ {\isasymnot}\ \isaconst{free}\ \isavar{i}\ {\isacharparenleft}{\kern0pt}\isactrlbold {\isasymlambda}{\isacharparenleft}{\kern0pt}\isactrlbold {\isasymlambda}\isavar{{\isasymPhi}}{\isacharparenright}{\kern0pt}{\isacharparenright}{\kern0pt}{\isasymrbrakk}\ {\isasymLongrightarrow}\ \isavar{{\isasymGamma}}\ {\isasymturnstile}\ \isaconst{bsub}\ \isavar{x}\ \isavar{c}}%
}%
\SNIP{SIGA-Paper-Statements:context:sgf-hostG+2-0}{%
\isakeywordONE{context}\isamarkupfalse%
\ sgf{\isacharunderscore}{\kern0pt}hostG%
}%
\SNIP{SIGA-Paper-Statements:thm:sgv-iga-incl-0}{%
\isakeywordONE{thm}\isamarkupfalse%
\ sgv{\isacharunderscore}{\kern0pt}iga{\isacharunderscore}{\kern0pt}incl%
\isanewline%
}%
\SNIP{SIGA-Paper-Statements:thm:sgv-iga-incl-1}{%
\isa{\isaconst{prf{\isacharunderscore}{\kern0pt}derives{\isachardot}{\kern0pt}entails}\ \isaconst{gi{\isachardot}{\kern0pt}derives}\ \isavar{{\isasymGamma}}\ \isavar{c}\ {\isasymLongrightarrow}\ \isavar{{\isasymGamma}}\ {\isasymturnstile}\ \isavar{c}}%
}%
\SNIP{SIGA-Paper-Statements:thm:sgv-gcalc-gfix-0}{%
\isakeywordONE{thm}\isamarkupfalse%
\ sgv{\isacharunderscore}{\kern0pt}gcalc{\isacharunderscore}{\kern0pt}gfix%
\isanewline%
}%
\SNIP{SIGA-Paper-Statements:thm:sgv-gcalc-gfix-1}{%
\isa{\isaconst{gcalc{\isacharunderscore}{\kern0pt}gfix}\ {\isacharparenleft}{\kern0pt}{\isasymVdash}{\isacharparenright}{\kern0pt}}%
}%
\SNIP{SIGA-Paper-Statements:thm:sgv-ir-gfix-par-0}{%
\isakeywordONE{thm}\isamarkupfalse%
\ sgv{\isacharunderscore}{\kern0pt}ir{\isacharunderscore}{\kern0pt}gfix{\isacharunderscore}{\kern0pt}par%
\isanewline%
}%
\SNIP{SIGA-Paper-Statements:thm:sgv-ir-gfix-par-1}{%
\isa{{\isasymlbrakk}\isaconst{posP}\ {\isadigit{1}}\ \isavar{{\isasymPhi}}{\isacharsemicolon}{\kern0pt}\ \isavar{{\isasymGamma}}\ {\isasymVdash}\ \isaconst{trmGfix}\ \isavar{{\isasymPhi}}\ \isactrlbold {\isasymcdot}\ \isavar{x}{\isacharsemicolon}{\kern0pt}\ \isaconst{trmVar}\ \isavar{i}\ \isactrlbold N\ {\isasymtriangleright}\ \isaconst{bsub}\ {\isacharparenleft}{\kern0pt}\isaconst{trmVar}\ \isavar{i}{\isacharparenright}{\kern0pt}\ {\isacharparenleft}{\kern0pt}\isaconst{asub}\ {\isacharparenleft}{\kern0pt}\isactrlbold {\isasymlambda}\isavar{c}{\isacharparenright}{\kern0pt}\ \isavar{{\isasymPhi}}{\isacharparenright}{\kern0pt}\ {\isasymtriangleright}\ \isavar{{\isasymGamma}}\ {\isasymVdash}\ \isaconst{bsub}\ {\isacharparenleft}{\kern0pt}\isaconst{trmVar}\ \isavar{i}{\isacharparenright}{\kern0pt}\ \isavar{c}{\isacharsemicolon}{\kern0pt}\ \isavar{{\isasymGamma}}\ {\isasymVdash}\ \isavar{x}\ \isactrlbold N{\isacharsemicolon}{\kern0pt}\ \isaconst{wft}\ \isavar{{\isasymPhi}}{\isacharsemicolon}{\kern0pt}\ \isaconst{wft}\ \isavar{c}{\isacharsemicolon}{\kern0pt}\ {\isasymnot}\ \isaconst{free}\ \isavar{i}\ \isavar{{\isasymGamma}}{\isacharsemicolon}{\kern0pt}\ {\isasymnot}\ \isaconst{free}\ \isavar{i}\ {\isacharparenleft}{\kern0pt}\isactrlbold {\isasymlambda}\isavar{c}{\isacharparenright}{\kern0pt}{\isacharsemicolon}{\kern0pt}\ {\isasymnot}\ \isaconst{free}\ \isavar{i}\ {\isacharparenleft}{\kern0pt}\isactrlbold {\isasymlambda}{\isacharparenleft}{\kern0pt}\isactrlbold {\isasymlambda}\isavar{{\isasymPhi}}{\isacharparenright}{\kern0pt}{\isacharparenright}{\kern0pt}{\isasymrbrakk}\ {\isasymLongrightarrow}\ \isavar{{\isasymGamma}}\ {\isasymVdash}\ \isaconst{bsub}\ \isavar{x}\ \isavar{c}}%
}%
\SNIP{SIGA-Paper-Statements:context:sri-tab-re+5-0}{%
\isakeywordONE{context}\isamarkupfalse%
\ sri{\isacharunderscore}{\kern0pt}tab{\isacharunderscore}{\kern0pt}re%
}%
\SNIP{SIGA-Paper-Statements:thm:sgm-n2pr-der-0}{%
\isakeywordONE{thm}\isamarkupfalse%
\ sgm{\isacharunderscore}{\kern0pt}n{\isadigit{2}}pr{\isacharunderscore}{\kern0pt}der%
\isanewline%
}%
\SNIP{SIGA-Paper-Statements:thm:sgm-n2pr-der-1}{%
\isa{{\isasymlbrakk}\isaconst{sri{\isacharunderscore}{\kern0pt}host}\ \isafree{slt}\ \isafree{sR}\ \isafree{E}\ \isafree{ar}\ \isafree{lv}\ \isafree{ante}\ \isavar{X}{\isacharsemicolon}{\kern0pt}\ \isaconst{n{\isadigit{2}}pr}\ {\isacharparenleft}{\kern0pt}{\isasymlambda}\isabound{x}\ \isabound{y}{\isachardot}{\kern0pt}\ {\isasymlbrace}\isaconst{try{\isacharunderscore}{\kern0pt}rule}\ \isavar{X}\ \isabound{x}\ \isabound{y}{\isasymrbrace}{\isacharparenright}{\kern0pt}{\isasymrbrakk}\ {\isasymLongrightarrow}\ \isaconst{n{\isadigit{2}}pr}\ {\isacharparenleft}{\kern0pt}{\isasymlambda}\isabound{x}\ \isabound{y}{\isachardot}{\kern0pt}\ {\isasymlbrace}\isaconst{try{\isacharunderscore}{\kern0pt}rule}\ {\isacharparenleft}{\kern0pt}\isaconst{sri{\isacharunderscore}{\kern0pt}host{\isachardot}{\kern0pt}sri{\isacharunderscore}{\kern0pt}derives}\ \isafree{E}\ \isafree{ar}\ \isafree{ante}\ \isavar{X}\ {\isacharparenleft}{\kern0pt}{\isasymlambda}{\isacharunderscore}{\kern0pt}\ {\isacharunderscore}{\kern0pt}{\isachardot}{\kern0pt}\ {\isacharbrackleft}{\kern0pt}{\isacharbrackright}{\kern0pt}{\isacharparenright}{\kern0pt}{\isacharparenright}{\kern0pt}\ \isabound{x}\ \isabound{y}{\isasymrbrace}{\isacharparenright}{\kern0pt}}%
}%
\SNIP{SIGA-Paper-Statements:thm:sgm-gfix-n2pr-der-0}{%
\isakeywordONE{thm}\isamarkupfalse%
\ sgm{\isacharunderscore}{\kern0pt}gfix{\isacharunderscore}{\kern0pt}n{\isadigit{2}}pr{\isacharunderscore}{\kern0pt}der%
\isanewline%
}%
\SNIP{SIGA-Paper-Statements:thm:sgm-gfix-n2pr-der-1}{%
\isa{\isaconst{n{\isadigit{2}}pr}\ {\isacharparenleft}{\kern0pt}{\isasymlambda}\isabound{x}\ \isabound{y}{\isachardot}{\kern0pt}\ {\isasymlbrace}\isaconst{try{\isacharunderscore}{\kern0pt}rule}\ {\isacharparenleft}{\kern0pt}\isaconst{sri{\isacharunderscore}{\kern0pt}host{\isachardot}{\kern0pt}sri{\isacharunderscore}{\kern0pt}derives}\ \isafree{E}\ \isafree{ar}\ \isafree{ante}\ \isaconst{sgf{\isacharunderscore}{\kern0pt}gfix}\ {\isacharparenleft}{\kern0pt}{\isasymlambda}{\isacharunderscore}{\kern0pt}\ {\isacharunderscore}{\kern0pt}{\isachardot}{\kern0pt}\ {\isacharbrackleft}{\kern0pt}{\isacharbrackright}{\kern0pt}{\isacharparenright}{\kern0pt}{\isacharparenright}{\kern0pt}\ \isabound{x}\ \isabound{y}{\isasymrbrace}{\isacharparenright}{\kern0pt}}%
}%
\SNIP{SIGA-Paper-Statements:thm:sgm-der-pr-0}{%
\isakeywordONE{thm}\isamarkupfalse%
\ sgm{\isacharunderscore}{\kern0pt}der{\isacharunderscore}{\kern0pt}pr%
\isanewline%
}%
\SNIP{SIGA-Paper-Statements:thm:sgm-der-pr-1}{%
\isa{{\isasymlbrakk}\isaconst{sri{\isacharunderscore}{\kern0pt}host}\ \isafree{slt}\ \isafree{sR}\ \isafree{E}\ \isafree{ar}\ \isafree{lv}\ \isafree{ante}\ \isavar{X}{\isacharsemicolon}{\kern0pt}\ \isaconst{n{\isadigit{2}}pr}\ {\isacharparenleft}{\kern0pt}{\isasymlambda}\isabound{x}\ \isabound{y}{\isachardot}{\kern0pt}\ {\isasymlbrace}\isaconst{try{\isacharunderscore}{\kern0pt}rule}\ \isavar{X}\ \isabound{x}\ \isabound{y}{\isasymrbrace}{\isacharparenright}{\kern0pt}{\isacharsemicolon}{\kern0pt}\ \isaconst{n{\isadigit{2}}pr}\ {\isacharparenleft}{\kern0pt}{\isasymlambda}\isabound{x}\ \isabound{y}{\isachardot}{\kern0pt}\ {\isasymlbrace}\isavar{P}\ \isabound{x}\ \isabound{y}{\isasymrbrace}{\isacharparenright}{\kern0pt}{\isacharsemicolon}{\kern0pt}\ \isaconst{n{\isadigit{2}}pr}\ {\isacharparenleft}{\kern0pt}{\isasymlambda}\isabound{x}\ \isabound{y}{\isachardot}{\kern0pt}\ {\isasymlbrace}\isavar{H}\ \isabound{x}\ \isabound{y}{\isasymrbrace}{\isacharparenright}{\kern0pt}{\isacharsemicolon}{\kern0pt}\ \isaconst{n{\isadigit{2}}pr}\ {\isacharparenleft}{\kern0pt}{\isasymlambda}\isabound{x}\ \isabound{y}{\isachardot}{\kern0pt}\ {\isasymlbrace}\isavar{c}\ \isabound{x}\ \isabound{y}{\isasymrbrace}{\isacharparenright}{\kern0pt}{\isasymrbrakk}\ {\isasymLongrightarrow}\ \isaconst{n{\isadigit{2}}pr}\ {\isacharparenleft}{\kern0pt}{\isasymlambda}\isabound{x}\ \isabound{y}{\isachardot}{\kern0pt}\ {\isasymlbrace}\isaconst{sri{\isacharunderscore}{\kern0pt}host{\isachardot}{\kern0pt}sri{\isacharunderscore}{\kern0pt}derives}\ \isafree{E}\ \isafree{ar}\ \isafree{ante}\ \isavar{X}\ {\isacharparenleft}{\kern0pt}{\isasymlambda}{\isacharunderscore}{\kern0pt}\ {\isacharunderscore}{\kern0pt}{\isachardot}{\kern0pt}\ {\isacharbrackleft}{\kern0pt}{\isacharbrackright}{\kern0pt}{\isacharparenright}{\kern0pt}\ {\isacharparenleft}{\kern0pt}\isavar{P}\ \isabound{x}\ \isabound{y}{\isacharparenright}{\kern0pt}\ {\isacharparenleft}{\kern0pt}\isavar{H}\ \isabound{x}\ \isabound{y}{\isacharparenright}{\kern0pt}\ {\isacharparenleft}{\kern0pt}\isavar{c}\ \isabound{x}\ \isabound{y}{\isacharparenright}{\kern0pt}{\isasymrbrace}{\isacharparenright}{\kern0pt}}%
}%
\SNIP{SIGA-Paper-Statements:thm:sgm-gfix-host-0}{%
\isakeywordONE{thm}\isamarkupfalse%
\ sgm{\isacharunderscore}{\kern0pt}gfix{\isacharunderscore}{\kern0pt}host%
\isanewline%
}%
\SNIP{SIGA-Paper-Statements:thm:sgm-gfix-host-1}{%
\isa{\isaconst{sri{\isacharunderscore}{\kern0pt}host}\ \isafree{slt}\ \isafree{sR}\ \isafree{E}\ \isafree{ar}\ \isafree{lv}\ \isafree{ante}\ \isaconst{sgf{\isacharunderscore}{\kern0pt}gfix}}%
}%
\SNIP{SIGA-Paper-Statements:thm:sgm-primrec-gfix-iff-0}{%
\isakeywordONE{thm}\isamarkupfalse%
\ sgm{\isacharunderscore}{\kern0pt}primrec{\isacharunderscore}{\kern0pt}gfix{\isacharunderscore}{\kern0pt}iff%
\isanewline%
}%
\SNIP{SIGA-Paper-Statements:thm:sgm-primrec-gfix-iff-1}{%
\isa{\isaconst{sgm{\isacharunderscore}{\kern0pt}primrec{\isacharunderscore}{\kern0pt}gfix}\ \isavar{P}\ \isavar{{\isasymGamma}}\ \isavar{c}\ {\isacharequal}{\kern0pt}\ \isaconst{sgf{\isacharunderscore}{\kern0pt}gfix}\ \isavar{P}\ \isavar{{\isasymGamma}}\ \isavar{c}}%
}%
\SNIP{SIGA-Paper-Statements:thm:sgm-gfix-entails-re-0}{%
\isakeywordONE{thm}\isamarkupfalse%
\ sgm{\isacharunderscore}{\kern0pt}gfix{\isacharunderscore}{\kern0pt}entails{\isacharunderscore}{\kern0pt}re%
\isanewline%
}%
\SNIP{SIGA-Paper-Statements:thm:sgm-gfix-entails-re-1}{%
\isa{\isaconst{renp}\ {\isacharparenleft}{\kern0pt}{\isasymlambda}\isabound{z}{\isachardot}{\kern0pt}\ \isaconst{prf{\isacharunderscore}{\kern0pt}derives{\isachardot}{\kern0pt}entails}\ {\isacharparenleft}{\kern0pt}\isaconst{sri{\isacharunderscore}{\kern0pt}host{\isachardot}{\kern0pt}sri{\isacharunderscore}{\kern0pt}derives}\ \isafree{E}\ \isafree{ar}\ \isafree{ante}\ \isaconst{sgf{\isacharunderscore}{\kern0pt}gfix}\ {\isacharparenleft}{\kern0pt}{\isasymlambda}{\isacharunderscore}{\kern0pt}\ {\isacharunderscore}{\kern0pt}{\isachardot}{\kern0pt}\ {\isacharbrackleft}{\kern0pt}{\isacharbrackright}{\kern0pt}{\isacharparenright}{\kern0pt}{\isacharparenright}{\kern0pt}\ {\isacharparenleft}{\kern0pt}\isaconst{decode}\ {\isacharparenleft}{\kern0pt}\isaconst{cpx}\ \isabound{z}{\isacharparenright}{\kern0pt}{\isacharparenright}{\kern0pt}\ {\isacharparenleft}{\kern0pt}\isaconst{decode}\ {\isacharparenleft}{\kern0pt}\isaconst{cpy}\ \isabound{z}{\isacharparenright}{\kern0pt}{\isacharparenright}{\kern0pt}{\isacharparenright}{\kern0pt}}%
}%
\SNIP{SIGA-Paper-Statements:context:sri-tab+9-0}{%
\isakeywordONE{context}\isamarkupfalse%
\ sri{\isacharunderscore}{\kern0pt}tab%
}%
\SNIP{SIGA-Paper-Statements:thm:sgm-pos-iff-0}{%
\isakeywordONE{thm}\isamarkupfalse%
\ sgm{\isacharunderscore}{\kern0pt}pos{\isacharunderscore}{\kern0pt}iff%
\isanewline%
}%
\SNIP{SIGA-Paper-Statements:thm:sgm-pos-iff-1}{%
\isa{\isaconst{sgf{\isacharunderscore}{\kern0pt}pos}\ \isavar{k}\ \isavar{t}\ {\isacharequal}{\kern0pt}\ {\isacharparenleft}{\kern0pt}{\isasymnot}\ \isaconst{free}\ \isavar{k}\ \isavar{t}\ {\isasymor}\ {\isacharparenleft}{\kern0pt}{\isasymexists}\isabound{a}\ \isabound{b}{\isachardot}{\kern0pt}\ \isavar{t}\ {\isacharequal}{\kern0pt}\ \isabound{a}\ \isactrlbold {\isasymor}\ \isabound{b}\ {\isasymand}\ \isaconst{sgf{\isacharunderscore}{\kern0pt}pos}\ \isavar{k}\ \isabound{a}\ {\isasymand}\ \isaconst{sgf{\isacharunderscore}{\kern0pt}pos}\ \isavar{k}\ \isabound{b}{\isacharparenright}{\kern0pt}\ {\isasymor}\ {\isacharparenleft}{\kern0pt}{\isasymexists}\isabound{a}{\isachardot}{\kern0pt}\ \isavar{t}\ {\isacharequal}{\kern0pt}\ \isactrlbold {\isasymnot}\isabound{a}\ {\isasymand}\ \isaconst{sgf{\isacharunderscore}{\kern0pt}neg}\ \isavar{k}\ \isabound{a}{\isacharparenright}{\kern0pt}\ {\isasymor}\ {\isacharparenleft}{\kern0pt}{\isasymexists}\isabound{u}{\isachardot}{\kern0pt}\ \isavar{t}\ {\isacharequal}{\kern0pt}\ \isaconst{trmVar}\ \isavar{k}\ \isactrlbold {\isasymcdot}\ \isabound{u}\ {\isasymand}\ \isaconst{sgf{\isacharunderscore}{\kern0pt}slot}\ \isavar{k}\ \isabound{u}{\isacharparenright}{\kern0pt}\ {\isasymor}\ {\isacharparenleft}{\kern0pt}{\isasymexists}\isabound{b}{\isachardot}{\kern0pt}\ \isavar{t}\ {\isacharequal}{\kern0pt}\ \isactrlbold A\ \isactrlbold {\isasymcdot}\ {\isacharparenleft}{\kern0pt}\isactrlbold {\isasymlambda}\isabound{b}{\isacharparenright}{\kern0pt}\ {\isasymand}\ \isaconst{sgf{\isacharunderscore}{\kern0pt}pos}\ {\isacharparenleft}{\kern0pt}\isaconst{Suc}\ \isavar{k}{\isacharparenright}{\kern0pt}\ \isabound{b}{\isacharparenright}{\kern0pt}\ {\isasymor}\ {\isacharparenleft}{\kern0pt}{\isasymexists}\isabound{k{\isadigit{0}}}\ \isabound{ts}\ \isabound{b}{\isachardot}{\kern0pt}\ \isavar{t}\ {\isacharequal}{\kern0pt}\ \isaconst{sri{\isacharunderscore}{\kern0pt}F}\ \isabound{k{\isadigit{0}}}\ \isabound{ts}\ \isabound{b}\ {\isasymand}\ \isabound{k{\isadigit{0}}}\ {\isasymin}\ \isafree{E}\ {\isasymand}\ \isaconst{length}\ \isabound{ts}\ {\isacharequal}{\kern0pt}\ \isafree{ar}\ \isabound{k{\isadigit{0}}}\ {\isasymand}\ {\isacharparenleft}{\kern0pt}{\isasymforall}\isabound{u}{\isasymin}\isaconst{set}\ \isabound{ts}{\isachardot}{\kern0pt}\ \isaconst{sgf{\isacharunderscore}{\kern0pt}slot}\ \isavar{k}\ \isabound{u}{\isacharparenright}{\kern0pt}\ {\isasymand}\ \isaconst{sgf{\isacharunderscore}{\kern0pt}pos}\ \isavar{k}\ \isabound{b}{\isacharparenright}{\kern0pt}{\isacharparenright}{\kern0pt}}%
}%
\SNIP{SIGA-Paper-Statements:thm:sgm-neg-iff-0}{%
\isakeywordONE{thm}\isamarkupfalse%
\ sgm{\isacharunderscore}{\kern0pt}neg{\isacharunderscore}{\kern0pt}iff%
\isanewline%
}%
\SNIP{SIGA-Paper-Statements:thm:sgm-neg-iff-1}{%
\isa{\isaconst{sgf{\isacharunderscore}{\kern0pt}neg}\ \isavar{k}\ \isavar{t}\ {\isacharequal}{\kern0pt}\ {\isacharparenleft}{\kern0pt}{\isasymnot}\ \isaconst{free}\ \isavar{k}\ \isavar{t}\ {\isasymor}\ {\isacharparenleft}{\kern0pt}{\isasymexists}\isabound{a}\ \isabound{b}{\isachardot}{\kern0pt}\ \isavar{t}\ {\isacharequal}{\kern0pt}\ \isabound{a}\ \isactrlbold {\isasymor}\ \isabound{b}\ {\isasymand}\ \isaconst{sgf{\isacharunderscore}{\kern0pt}neg}\ \isavar{k}\ \isabound{a}\ {\isasymand}\ \isaconst{sgf{\isacharunderscore}{\kern0pt}neg}\ \isavar{k}\ \isabound{b}{\isacharparenright}{\kern0pt}\ {\isasymor}\ {\isacharparenleft}{\kern0pt}{\isasymexists}\isabound{a}{\isachardot}{\kern0pt}\ \isavar{t}\ {\isacharequal}{\kern0pt}\ \isactrlbold {\isasymnot}\isabound{a}\ {\isasymand}\ \isaconst{sgf{\isacharunderscore}{\kern0pt}pos}\ \isavar{k}\ \isabound{a}{\isacharparenright}{\kern0pt}\ {\isasymor}\ {\isacharparenleft}{\kern0pt}{\isasymexists}\isabound{b}{\isachardot}{\kern0pt}\ \isavar{t}\ {\isacharequal}{\kern0pt}\ \isactrlbold A\ \isactrlbold {\isasymcdot}\ {\isacharparenleft}{\kern0pt}\isactrlbold {\isasymlambda}\isabound{b}{\isacharparenright}{\kern0pt}\ {\isasymand}\ \isaconst{sgf{\isacharunderscore}{\kern0pt}neg}\ {\isacharparenleft}{\kern0pt}\isaconst{Suc}\ \isavar{k}{\isacharparenright}{\kern0pt}\ \isabound{b}{\isacharparenright}{\kern0pt}{\isacharparenright}{\kern0pt}}%
}%
\SNIP{SIGA-Paper-Statements:context:sri-tab-rev+2-0}{%
\isakeywordONE{context}\isamarkupfalse%
\ sri{\isacharunderscore}{\kern0pt}tab{\isacharunderscore}{\kern0pt}rev%
}%
\SNIP{SIGA-Paper-Statements:thm:sgm-gfix-sound-0}{%
\isakeywordONE{thm}\isamarkupfalse%
\ sgm{\isacharunderscore}{\kern0pt}gfix{\isacharunderscore}{\kern0pt}sound%
\isanewline%
}%
\SNIP{SIGA-Paper-Statements:thm:sgm-gfix-sound-1}{%
\isa{\isaconst{sri{\isacharunderscore}{\kern0pt}sound}\ \isafree{slt}\ \isafree{sR}\ \isafree{E}\ \isafree{ar}\ \isafree{lv}\ \isafree{ante}\ \isaconst{sgf{\isacharunderscore}{\kern0pt}gfix}}%
}%
\SNIP{SIGA-Paper-Statements:thm:sgm-gfix-ati-not-admissible-0}{%
\isakeywordONE{thm}\isamarkupfalse%
\ sgm{\isacharunderscore}{\kern0pt}gfix{\isacharunderscore}{\kern0pt}ati{\isacharunderscore}{\kern0pt}not{\isacharunderscore}{\kern0pt}admissible%
\isanewline%
}%
\SNIP{SIGA-Paper-Statements:thm:sgm-gfix-ati-not-admissible-1}{%
\isa{{\isasymnot}\ {\isacharparenleft}{\kern0pt}{\isasymforall}\isabound{{\isasymGamma}}\ \isabound{u}{\isachardot}{\kern0pt}\ \isaconst{prf{\isacharunderscore}{\kern0pt}derives{\isachardot}{\kern0pt}entails}\ {\isacharparenleft}{\kern0pt}\isaconst{sri{\isacharunderscore}{\kern0pt}host{\isachardot}{\kern0pt}sri{\isacharunderscore}{\kern0pt}derives}\ \isafree{E}\ \isafree{ar}\ \isafree{ante}\ \isaconst{sgf{\isacharunderscore}{\kern0pt}gfix}\ {\isacharparenleft}{\kern0pt}{\isasymlambda}{\isacharunderscore}{\kern0pt}\ {\isacharunderscore}{\kern0pt}{\isachardot}{\kern0pt}\ {\isacharbrackleft}{\kern0pt}{\isacharbrackright}{\kern0pt}{\isacharparenright}{\kern0pt}{\isacharparenright}{\kern0pt}\ \isabound{{\isasymGamma}}\ {\isacharparenleft}{\kern0pt}\isactrlbold A\ \isactrlbold {\isasymcdot}\ {\isacharparenleft}{\kern0pt}\isactrlbold {\isasymlambda}{\isacharparenleft}{\kern0pt}{\isacharparenleft}{\kern0pt}{\isasymupharpoonleft}\isabound{u}{\isacharparenright}{\kern0pt}\ \isactrlbold {\isasymcdot}\ \isactrlbold v\isactrlsub {\isadigit{0}}\ \isactrlbold B{\isacharparenright}{\kern0pt}{\isacharparenright}{\kern0pt}{\isacharparenright}{\kern0pt}\ {\isasymlongrightarrow}\ \isaconst{prf{\isacharunderscore}{\kern0pt}derives{\isachardot}{\kern0pt}entails}\ {\isacharparenleft}{\kern0pt}\isaconst{sri{\isacharunderscore}{\kern0pt}host{\isachardot}{\kern0pt}sri{\isacharunderscore}{\kern0pt}derives}\ \isafree{E}\ \isafree{ar}\ \isafree{ante}\ \isaconst{sgf{\isacharunderscore}{\kern0pt}gfix}\ {\isacharparenleft}{\kern0pt}{\isasymlambda}{\isacharunderscore}{\kern0pt}\ {\isacharunderscore}{\kern0pt}{\isachardot}{\kern0pt}\ {\isacharbrackleft}{\kern0pt}{\isacharbrackright}{\kern0pt}{\isacharparenright}{\kern0pt}{\isacharparenright}{\kern0pt}\ \isabound{{\isasymGamma}}\ {\isacharparenleft}{\kern0pt}\isactrlbold A\ \isactrlbold {\isasymcdot}\ \isabound{u}\ \isactrlbold B{\isacharparenright}{\kern0pt}{\isacharparenright}{\kern0pt}}%
}%
\SNIP{SIGA-Paper-Statements:context:sri-sound+4-0}{%
\isakeywordONE{context}\isamarkupfalse%
\ sri{\isacharunderscore}{\kern0pt}sound%
}%
\SNIP{SIGA-Paper-Statements:thm:sgm-halting-undecided-re-0}{%
\isakeywordONE{thm}\isamarkupfalse%
\ sgm{\isacharunderscore}{\kern0pt}halting{\isacharunderscore}{\kern0pt}undecided{\isacharunderscore}{\kern0pt}re%
\isanewline%
}%
\SNIP{SIGA-Paper-Statements:thm:sgm-halting-undecided-re-1}{%
\isa{\isaconst{renp}\ {\isacharparenleft}{\kern0pt}{\isasymlambda}\isabound{x}{\isachardot}{\kern0pt}\ {\isasymemptyset}\ {\isasymturnstile}\ \isaconst{ouniv}\ \isabound{x}{\isacharparenright}{\kern0pt}\ {\isasymLongrightarrow}\ {\isasymexists}\isabound{x}{\isachardot}{\kern0pt}\ \isabound{x}\ {\isasymin}\ {\isacharminus}{\kern0pt}\ \isaconst{diagK}\ {\isasymand}\ {\isasymnot}\ {\isasymemptyset}\ {\isasymturnstile}\ \isactrlbold A\ \isactrlbold {\isasymcdot}\ \isaconst{ofam}\ \isabound{x}\ {\isasymand}\ {\isasymnot}\ {\isasymemptyset}\ {\isasymturnstile}\ \isactrlbold {\isasymnot}\isactrlbold A\ \isactrlbold {\isasymcdot}\ \isaconst{ofam}\ \isabound{x}}%
}%
\SNIP{SIGA-Paper-Statements:thm:sgm-no-biv-re-0}{%
\isakeywordONE{thm}\isamarkupfalse%
\ sgm{\isacharunderscore}{\kern0pt}no{\isacharunderscore}{\kern0pt}biv{\isacharunderscore}{\kern0pt}re%
\isanewline%
}%
\SNIP{SIGA-Paper-Statements:thm:sgm-no-biv-re-1}{%
\isa{\isaconst{renp}\ {\isacharparenleft}{\kern0pt}{\isasymlambda}\isabound{x}{\isachardot}{\kern0pt}\ {\isasymemptyset}\ {\isasymturnstile}\ \isaconst{ouniv}\ \isabound{x}{\isacharparenright}{\kern0pt}\ {\isasymLongrightarrow}\ {\isasymexists}\isabound{x}{\isachardot}{\kern0pt}\ \isabound{x}\ {\isasymin}\ {\isacharminus}{\kern0pt}\ \isaconst{diagK}\ {\isasymand}\ {\isasymnot}\ {\isasymemptyset}\ {\isasymturnstile}\ \isactrlbold A\ \isactrlbold {\isasymcdot}\ \isaconst{ofam}\ \isabound{x}\ \isactrlbold B}%
}%
\SNIP{SIGA-Paper-Statements:thm:sgm-ati-not-admissible-re-0}{%
\isakeywordONE{thm}\isamarkupfalse%
\ sgm{\isacharunderscore}{\kern0pt}ati{\isacharunderscore}{\kern0pt}not{\isacharunderscore}{\kern0pt}admissible{\isacharunderscore}{\kern0pt}re%
\isanewline%
}%
\SNIP{SIGA-Paper-Statements:thm:sgm-ati-not-admissible-re-1}{%
\isa{\isaconst{renp}\ {\isacharparenleft}{\kern0pt}{\isasymlambda}\isabound{x}{\isachardot}{\kern0pt}\ {\isasymemptyset}\ {\isasymturnstile}\ \isaconst{ouniv}\ \isabound{x}{\isacharparenright}{\kern0pt}\ {\isasymLongrightarrow}\ {\isasymnot}\ {\isacharparenleft}{\kern0pt}{\isasymforall}\isabound{{\isasymGamma}}\ \isabound{u}{\isachardot}{\kern0pt}\ \isabound{{\isasymGamma}}\ {\isasymturnstile}\ \isactrlbold A\ \isactrlbold {\isasymcdot}\ {\isacharparenleft}{\kern0pt}\isactrlbold {\isasymlambda}{\isacharparenleft}{\kern0pt}{\isacharparenleft}{\kern0pt}{\isasymupharpoonleft}\isabound{u}{\isacharparenright}{\kern0pt}\ \isactrlbold {\isasymcdot}\ \isactrlbold v\isactrlsub {\isadigit{0}}\ \isactrlbold B{\isacharparenright}{\kern0pt}{\isacharparenright}{\kern0pt}\ {\isasymlongrightarrow}\ \isabound{{\isasymGamma}}\ {\isasymturnstile}\ \isactrlbold A\ \isactrlbold {\isasymcdot}\ \isabound{u}\ \isactrlbold B{\isacharparenright}{\kern0pt}}%
}%
\SNIP{SIGA-Paper-Statements:thm:sgm-ouniv-sound-0}{%
\isakeywordONE{thm}\isamarkupfalse%
\ sgm{\isacharunderscore}{\kern0pt}ouniv{\isacharunderscore}{\kern0pt}sound%
\isanewline%
}%
\SNIP{SIGA-Paper-Statements:thm:sgm-ouniv-sound-1}{%
\isa{{\isasymemptyset}\ {\isasymturnstile}\ \isaconst{ouniv}\ \isavar{x}\ {\isasymLongrightarrow}\ \isavar{x}\ {\isasymin}\ {\isacharminus}{\kern0pt}\ \isaconst{diagK}}%
}%
\SNIP{SIGA-Paper-Statements:thm:sri-no-contra-0}{%
\isakeywordONE{thm}\isamarkupfalse%
\ sri{\isacharunderscore}{\kern0pt}no{\isacharunderscore}{\kern0pt}contra%
\isanewline%
}%
\SNIP{SIGA-Paper-Statements:thm:sri-no-contra-1}{%
\isa{{\isasymlbrakk}{\isasymemptyset}\ {\isasymturnstile}\ \isavar{c}{\isacharsemicolon}{\kern0pt}\ {\isasymemptyset}\ {\isasymturnstile}\ \isactrlbold {\isasymnot}\isavar{c}{\isasymrbrakk}\ {\isasymLongrightarrow}\ \isaconst{False}}%
}%
\SNIP{SIGA-Paper-Statements:context:gcalc-gfix-0}{%
\isakeywordONE{context}\isamarkupfalse%
\ gcalc{\isacharunderscore}{\kern0pt}gfix%
}%
\SNIP{SIGA-Paper-Statements:thm:gi-embed-0}{%
\isakeywordONE{thm}\isamarkupfalse%
\ gi{\isacharunderscore}{\kern0pt}embed%
\isanewline%
}%
\SNIP{SIGA-Paper-Statements:thm:gi-embed-1}{%
\isa{\isaconst{prf{\isacharunderscore}{\kern0pt}derives{\isachardot}{\kern0pt}entails}\ \isaconst{gi{\isachardot}{\kern0pt}derives}\ \isavar{H}\ \isavar{c}\ {\isasymLongrightarrow}\ \isavar{H}\ {\isasymturnstile}\ \isavar{c}}%
}%
\SNIP{SIGA-Paper-Statements:context:rga+45-0}{%
\isakeywordONE{context}\isamarkupfalse%
\ rga%
}%
\SNIP{SIGA-Paper-Statements:thm:sct-host-curry-0}{%
\isakeywordONE{thm}\isamarkupfalse%
\ sct{\isacharunderscore}{\kern0pt}host{\isacharunderscore}{\kern0pt}curry%
\isanewline%
}%
\SNIP{SIGA-Paper-Statements:thm:sct-host-curry-1}{%
\isa{\isaconst{sri{\isacharunderscore}{\kern0pt}host}\ \isaconst{sri{\isacharunderscore}{\kern0pt}nlt}\ \isaconst{sri{\isacharunderscore}{\kern0pt}nR}\ {\isacharbraceleft}{\kern0pt}{\isadigit{1}}{\isadigit{0}}{\isacharbraceright}{\kern0pt}\ {\isacharparenleft}{\kern0pt}{\isasymlambda}{\isacharunderscore}{\kern0pt}{\isachardot}{\kern0pt}\ {\isadigit{1}}{\isacharparenright}{\kern0pt}\ {\isacharparenleft}{\kern0pt}{\isasymlambda}{\isacharunderscore}{\kern0pt}{\isachardot}{\kern0pt}\ {\isadigit{0}}{\isacharparenright}{\kern0pt}\ \isaconst{sct{\isacharunderscore}{\kern0pt}ante}\ \isaconst{sri{\isacharunderscore}{\kern0pt}noX}\ {\isasymLongrightarrow}\ \isaconst{prf{\isacharunderscore}{\kern0pt}derives{\isachardot}{\kern0pt}entails}\ {\isacharparenleft}{\kern0pt}\isaconst{sri{\isacharunderscore}{\kern0pt}host{\isachardot}{\kern0pt}sri{\isacharunderscore}{\kern0pt}derives}\ {\isacharbraceleft}{\kern0pt}{\isadigit{1}}{\isadigit{0}}{\isacharbraceright}{\kern0pt}\ {\isacharparenleft}{\kern0pt}{\isasymlambda}{\isacharunderscore}{\kern0pt}{\isachardot}{\kern0pt}\ {\isadigit{1}}{\isacharparenright}{\kern0pt}\ \isaconst{sct{\isacharunderscore}{\kern0pt}ante}\ \isaconst{sri{\isacharunderscore}{\kern0pt}noX}\ {\isacharparenleft}{\kern0pt}{\isasymlambda}{\isacharunderscore}{\kern0pt}\ {\isacharunderscore}{\kern0pt}{\isachardot}{\kern0pt}\ {\isacharbrackleft}{\kern0pt}{\isacharbrackright}{\kern0pt}{\isacharparenright}{\kern0pt}{\isacharparenright}{\kern0pt}\ {\isasymemptyset}\ {\isacharparenleft}{\kern0pt}\isactrlbold {\isadigit{0}}\ \isactrlbold {\isacharequal}{\kern0pt}\ \isactrlbold n{\isadigit{1}}{\isacharparenright}{\kern0pt}}%
}%
\SNIP{SIGA-Paper-Statements:thm:sri-ord-num-0}{%
\isakeywordONE{thm}\isamarkupfalse%
\ sri{\isacharunderscore}{\kern0pt}ord{\isacharunderscore}{\kern0pt}num%
\isanewline%
}%
\SNIP{SIGA-Paper-Statements:thm:sri-ord-num-1}{%
\isa{\isaconst{sri{\isacharunderscore}{\kern0pt}ord}\ \isaconst{sri{\isacharunderscore}{\kern0pt}nR}}%
}%
\SNIP{SIGA-Paper-Statements:thm:sri-tab-numI-0}{%
\isakeywordONE{thm}\isamarkupfalse%
\ sri{\isacharunderscore}{\kern0pt}tab{\isacharunderscore}{\kern0pt}numI%
\isanewline%
}%
\SNIP{SIGA-Paper-Statements:thm:sri-tab-numI-1}{%
\isa{{\isasymlbrakk}{\isasymAnd}\isabound{k}{\isachardot}{\kern0pt}\ \isabound{k}\ {\isasymin}\ \isavar{E}\ {\isasymLongrightarrow}\ {\isadigit{1}}{\isadigit{0}}\ {\isasymle}\ \isabound{k}{\isacharsemicolon}{\kern0pt}\ {\isasymAnd}\isabound{k}\ \isabound{ts}\ \isabound{{\isasymsigma}}{\isachardot}{\kern0pt}\ {\isasymlbrakk}\isabound{k}\ {\isasymin}\ \isavar{E}{\isacharsemicolon}{\kern0pt}\ \isaconst{length}\ \isabound{ts}\ {\isacharequal}{\kern0pt}\ \isavar{ar}\ \isabound{k}{\isasymrbrakk}\ {\isasymLongrightarrow}\ \isabound{{\isasymsigma}}\ {\isasymdownharpoonleft}\ \isavar{ante}\ \isabound{k}\ \isabound{ts}\ {\isacharequal}{\kern0pt}\ \isavar{ante}\ \isabound{k}\ {\isacharparenleft}{\kern0pt}\isaconst{map}\ {\isacharparenleft}{\kern0pt}{\isacharparenleft}{\kern0pt}{\isasymdownharpoonleft}{\isacharparenright}{\kern0pt}\ \isabound{{\isasymsigma}}{\isacharparenright}{\kern0pt}\ \isabound{ts}{\isacharparenright}{\kern0pt}{\isacharsemicolon}{\kern0pt}\ {\isasymAnd}\isabound{k}\ \isabound{ts}{\isachardot}{\kern0pt}\ {\isasymlbrakk}\isabound{k}\ {\isasymin}\ \isavar{E}{\isacharsemicolon}{\kern0pt}\ \isaconst{length}\ \isabound{ts}\ {\isacharequal}{\kern0pt}\ \isavar{ar}\ \isabound{k}{\isacharsemicolon}{\kern0pt}\ {\isasymforall}\isabound{t}{\isasymin}\isaconst{set}\ \isabound{ts}{\isachardot}{\kern0pt}\ \isaconst{wftx}\ \isavar{E}\ \isabound{t}{\isasymrbrakk}\ {\isasymLongrightarrow}\ \isaconst{wftx}\ \isavar{E}\ {\isacharparenleft}{\kern0pt}\isavar{ante}\ \isabound{k}\ \isabound{ts}{\isacharparenright}{\kern0pt}{\isacharsemicolon}{\kern0pt}\ {\isasymAnd}\isabound{k}\ \isabound{ns}{\isachardot}{\kern0pt}\ {\isasymlbrakk}\isabound{k}\ {\isasymin}\ \isavar{E}{\isacharsemicolon}{\kern0pt}\ \isaconst{length}\ \isabound{ns}\ {\isacharequal}{\kern0pt}\ \isavar{ar}\ \isabound{k}{\isasymrbrakk}\ {\isasymLongrightarrow}\ \isaconst{sri{\isacharunderscore}{\kern0pt}gd}\ \isaconst{sri{\isacharunderscore}{\kern0pt}nlt}\ \isaconst{sri{\isacharunderscore}{\kern0pt}nR}\ \isavar{E}\ \isavar{lv}\ \isavar{ar}\ {\isacharparenleft}{\kern0pt}\isavar{lv}\ \isabound{k}{\isacharparenright}{\kern0pt}\ {\isacharparenleft}{\kern0pt}if\ {\isadigit{0}}\ {\isacharless}{\kern0pt}\ \isavar{ar}\ \isabound{k}\ then\ \isaconst{hd}\ \isabound{ns}\ else\ {\isadigit{0}}{\isacharparenright}{\kern0pt}\ {\isacharbraceleft}{\kern0pt}{\isacharbraceright}{\kern0pt}\ {\isacharbraceleft}{\kern0pt}{\isacharbraceright}{\kern0pt}\ {\isacharparenleft}{\kern0pt}\isavar{ante}\ \isabound{k}\ {\isacharparenleft}{\kern0pt}\isaconst{map}\ \isaconst{trm{\isacharunderscore}{\kern0pt}num}\ \isabound{ns}{\isacharparenright}{\kern0pt}{\isacharparenright}{\kern0pt}{\isasymrbrakk}\ {\isasymLongrightarrow}\ \isaconst{sri{\isacharunderscore}{\kern0pt}tab}\ \isaconst{sri{\isacharunderscore}{\kern0pt}nlt}\ \isaconst{sri{\isacharunderscore}{\kern0pt}nR}\ \isavar{E}\ \isavar{ar}\ \isavar{lv}\ \isavar{ante}}%
}%
\SNIP{SIGA-Paper-Statements:thm:sca-Q-wosr-0}{%
\isakeywordONE{thm}\isamarkupfalse%
\ sca{\isacharunderscore}{\kern0pt}Q{\isacharunderscore}{\kern0pt}wosr%
\isanewline%
}%
\SNIP{SIGA-Paper-Statements:thm:sca-Q-wosr-1}{%
\isa{{\isasymexists}\isabound{s}{\isachardot}{\kern0pt}\ \isaconst{wosr}\ \isabound{s}\ {\isacharparenleft}{\kern0pt}\isaconst{sca{\isacharunderscore}{\kern0pt}Q}\ \isactrlbold {\isasymcdot}\ {\isacharparenleft}{\kern0pt}\isactrlbold n\isavar{a}{\isacharparenright}{\kern0pt}\ \isactrlbold {\isasymcdot}\ {\isacharparenleft}{\kern0pt}\isactrlbold n\isavar{b}{\isacharparenright}{\kern0pt}{\isacharparenright}{\kern0pt}\ {\isasymlbrace}\isaconst{sca{\isacharunderscore}{\kern0pt}lt}\ \isavar{r}\ \isavar{a}\ \isavar{b}{\isasymrbrace}}%
}%
\SNIP{SIGA-Paper-Statements:thm:sca-R1-0}{%
\isakeywordONE{thm}\isamarkupfalse%
\ sca{\isacharunderscore}{\kern0pt}R{\isadigit{1}}%
\isanewline%
}%
\SNIP{SIGA-Paper-Statements:thm:sca-R1-1}{%
\isa{\isactrlbold {\isasymnot}\isactrlbold v\isactrlsub {\isadigit{0}}\ \isactrlbold {\isacharequal}{\kern0pt}\ \isactrlbold {\isadigit{0}}\ {\isasymtriangleright}\ \isactrlbold v\isactrlsub {\isadigit{0}}\ \isactrlbold N\ {\isasymtriangleright}\ {\isasymemptyset}\ {\isasymturnstile}\ \isaconst{sca{\isacharunderscore}{\kern0pt}Q}\ \isactrlbold {\isasymcdot}\ {\isacharparenleft}{\kern0pt}\isactrlbold S\ \isactrlbold v\isactrlsub {\isadigit{0}}{\isacharparenright}{\kern0pt}\ \isactrlbold {\isasymcdot}\ \isactrlbold v\isactrlsub {\isadigit{0}}}%
}%
\SNIP{SIGA-Paper-Statements:thm:sca-R2-0}{%
\isakeywordONE{thm}\isamarkupfalse%
\ sca{\isacharunderscore}{\kern0pt}R{\isadigit{2}}%
\isanewline%
}%
\SNIP{SIGA-Paper-Statements:thm:sca-R2-1}{%
\isa{\isactrlbold {\isasymnot}\isaconst{sca{\isacharunderscore}{\kern0pt}Q}\ \isactrlbold {\isasymcdot}\ \isactrlbold v\isactrlsub {\isadigit{0}}\ \isactrlbold {\isasymcdot}\ \isaconst{trmVar}\ {\isadigit{1}}\ {\isasymtriangleright}\ \isactrlbold {\isasymnot}\isaconst{trmVar}\ {\isadigit{1}}\ \isactrlbold {\isacharequal}{\kern0pt}\ \isactrlbold {\isadigit{0}}\ {\isasymtriangleright}\ \isaconst{trmVar}\ {\isadigit{1}}\ \isactrlbold N\ {\isasymtriangleright}\ \isactrlbold v\isactrlsub {\isadigit{0}}\ \isactrlbold N\ {\isasymtriangleright}\ {\isasymemptyset}\ {\isasymturnstile}\ \isactrlbold {\isasymnot}\isaconst{sca{\isacharunderscore}{\kern0pt}Q}\ \isactrlbold {\isasymcdot}\ \isactrlbold v\isactrlsub {\isadigit{0}}\ \isactrlbold {\isasymcdot}\ {\isacharparenleft}{\kern0pt}\isactrlbold S\ \isaconst{trmVar}\ {\isadigit{1}}{\isacharparenright}{\kern0pt}}%
}%
\SNIP{SIGA-Paper-Statements:thm:sca-aux-host-0}{%
\isakeywordONE{thm}\isamarkupfalse%
\ sca{\isacharunderscore}{\kern0pt}aux{\isacharunderscore}{\kern0pt}host%
\isanewline%
}%
\SNIP{SIGA-Paper-Statements:thm:sca-aux-host-1}{%
\isa{\isaconst{sri{\isacharunderscore}{\kern0pt}host}\ \isaconst{sri{\isacharunderscore}{\kern0pt}nlt}\ {\isacharparenleft}{\kern0pt}{\isasymlambda}{\isacharunderscore}{\kern0pt}{\isachardot}{\kern0pt}\ \isaconst{sca{\isacharunderscore}{\kern0pt}Q}{\isacharparenright}{\kern0pt}\ {\isacharbraceleft}{\kern0pt}{\isadigit{1}}{\isadigit{0}}{\isacharbraceright}{\kern0pt}\ {\isacharparenleft}{\kern0pt}{\isasymlambda}{\isacharunderscore}{\kern0pt}{\isachardot}{\kern0pt}\ {\isadigit{1}}{\isacharparenright}{\kern0pt}\ {\isacharparenleft}{\kern0pt}{\isasymlambda}{\isacharunderscore}{\kern0pt}{\isachardot}{\kern0pt}\ {\isadigit{0}}{\isacharparenright}{\kern0pt}\ \isaconst{sca{\isacharunderscore}{\kern0pt}ante}\ \isaconst{sri{\isacharunderscore}{\kern0pt}noX}}%
}%
\SNIP{SIGA-Paper-Statements:thm:sca-host-yablo-0}{%
\isakeywordONE{thm}\isamarkupfalse%
\ sca{\isacharunderscore}{\kern0pt}host{\isacharunderscore}{\kern0pt}yablo%
\isanewline%
}%
\SNIP{SIGA-Paper-Statements:thm:sca-host-yablo-1}{%
\isa{\isaconst{sri{\isacharunderscore}{\kern0pt}host}\ \isavar{slt}\ \isavar{sR}\ {\isacharbraceleft}{\kern0pt}{\isadigit{1}}{\isadigit{0}}{\isacharbraceright}{\kern0pt}\ {\isacharparenleft}{\kern0pt}{\isasymlambda}{\isacharunderscore}{\kern0pt}{\isachardot}{\kern0pt}\ {\isadigit{1}}{\isacharparenright}{\kern0pt}\ \isavar{lv}\ \isaconst{sca{\isacharunderscore}{\kern0pt}ante}\ \isaconst{sri{\isacharunderscore}{\kern0pt}noX}\ {\isasymLongrightarrow}\ \isaconst{prf{\isacharunderscore}{\kern0pt}derives{\isachardot}{\kern0pt}entails}\ {\isacharparenleft}{\kern0pt}\isaconst{sri{\isacharunderscore}{\kern0pt}host{\isachardot}{\kern0pt}sri{\isacharunderscore}{\kern0pt}derives}\ {\isacharbraceleft}{\kern0pt}{\isadigit{1}}{\isadigit{0}}{\isacharbraceright}{\kern0pt}\ {\isacharparenleft}{\kern0pt}{\isasymlambda}{\isacharunderscore}{\kern0pt}{\isachardot}{\kern0pt}\ {\isadigit{1}}{\isacharparenright}{\kern0pt}\ \isaconst{sca{\isacharunderscore}{\kern0pt}ante}\ \isaconst{sri{\isacharunderscore}{\kern0pt}noX}\ {\isacharparenleft}{\kern0pt}{\isasymlambda}{\isacharunderscore}{\kern0pt}\ {\isacharunderscore}{\kern0pt}{\isachardot}{\kern0pt}\ {\isacharbrackleft}{\kern0pt}{\isacharbrackright}{\kern0pt}{\isacharparenright}{\kern0pt}{\isacharparenright}{\kern0pt}\ {\isasymemptyset}\ {\isacharparenleft}{\kern0pt}\isactrlbold {\isadigit{0}}\ \isactrlbold {\isacharequal}{\kern0pt}\ \isactrlbold n{\isadigit{1}}{\isacharparenright}{\kern0pt}}%
}%
\SNIP{SIGA-Paper-Statements:thm:sgst-lt01-0}{%
\isakeywordONE{thm}\isamarkupfalse%
\ sgst{\isacharunderscore}{\kern0pt}lt{\isadigit{0}}{\isadigit{1}}%
\isanewline%
}%
\SNIP{SIGA-Paper-Statements:thm:sgst-lt01-1}{%
\isa{{\isasymemptyset}\ {\isasymturnstile}\ \isaconst{sri{\isacharunderscore}{\kern0pt}ltR}\ \isactrlbold {\isasymcdot}\ \isactrlbold {\isadigit{0}}\ \isactrlbold {\isasymcdot}\ {\isacharparenleft}{\kern0pt}\isactrlbold n{\isadigit{1}}{\isacharparenright}{\kern0pt}}%
}%
\SNIP{SIGA-Paper-Statements:thm:sgsi-host-g-0}{%
\isakeywordONE{thm}\isamarkupfalse%
\ sgsi{\isacharunderscore}{\kern0pt}host{\isacharunderscore}{\kern0pt}g%
\isanewline%
}%
\SNIP{SIGA-Paper-Statements:thm:sgsi-host-g-1}{%
\isa{\isaconst{sri{\isacharunderscore}{\kern0pt}host}\ \isaconst{sri{\isacharunderscore}{\kern0pt}nlt}\ \isaconst{sri{\isacharunderscore}{\kern0pt}nR}\ {\isacharbraceleft}{\kern0pt}{\isadigit{1}}{\isadigit{0}}{\isacharbraceright}{\kern0pt}\ {\isacharparenleft}{\kern0pt}{\isasymlambda}{\isacharunderscore}{\kern0pt}{\isachardot}{\kern0pt}\ {\isadigit{1}}{\isacharparenright}{\kern0pt}\ {\isacharparenleft}{\kern0pt}{\isasymlambda}{\isacharunderscore}{\kern0pt}{\isachardot}{\kern0pt}\ {\isadigit{0}}{\isacharparenright}{\kern0pt}\ \isaconst{sgst{\isacharunderscore}{\kern0pt}ante}\ \isaconst{sgsi{\isacharunderscore}{\kern0pt}Xg}}%
}%
\SNIP{SIGA-Paper-Statements:thm:sgsi-host-n-0}{%
\isakeywordONE{thm}\isamarkupfalse%
\ sgsi{\isacharunderscore}{\kern0pt}host{\isacharunderscore}{\kern0pt}n%
\isanewline%
}%
\SNIP{SIGA-Paper-Statements:thm:sgsi-host-n-1}{%
\isa{\isaconst{sri{\isacharunderscore}{\kern0pt}host}\ \isaconst{sri{\isacharunderscore}{\kern0pt}nlt}\ \isaconst{sri{\isacharunderscore}{\kern0pt}nR}\ {\isacharbraceleft}{\kern0pt}{\isadigit{1}}{\isadigit{0}}{\isacharbraceright}{\kern0pt}\ {\isacharparenleft}{\kern0pt}{\isasymlambda}{\isacharunderscore}{\kern0pt}{\isachardot}{\kern0pt}\ {\isadigit{1}}{\isacharparenright}{\kern0pt}\ {\isacharparenleft}{\kern0pt}{\isasymlambda}{\isacharunderscore}{\kern0pt}{\isachardot}{\kern0pt}\ {\isadigit{0}}{\isacharparenright}{\kern0pt}\ \isaconst{sgst{\isacharunderscore}{\kern0pt}ante}\ \isaconst{sgsi{\isacharunderscore}{\kern0pt}Xn}}%
}%
\SNIP{SIGA-Paper-Statements:thm:sgsi-rows-differ-0}{%
\isakeywordONE{thm}\isamarkupfalse%
\ sgsi{\isacharunderscore}{\kern0pt}rows{\isacharunderscore}{\kern0pt}differ%
\isanewline%
}%
\SNIP{SIGA-Paper-Statements:thm:sgsi-rows-differ-1}{%
\isa{\isaconst{sri{\isacharunderscore}{\kern0pt}host{\isachardot}{\kern0pt}sri{\isacharunderscore}{\kern0pt}derives}\ {\isacharbraceleft}{\kern0pt}{\isadigit{1}}{\isadigit{0}}{\isacharbraceright}{\kern0pt}\ {\isacharparenleft}{\kern0pt}{\isasymlambda}{\isacharunderscore}{\kern0pt}{\isachardot}{\kern0pt}\ {\isadigit{1}}{\isacharparenright}{\kern0pt}\ \isaconst{sgst{\isacharunderscore}{\kern0pt}ante}\ \isaconst{sgsi{\isacharunderscore}{\kern0pt}Xg}\ {\isacharparenleft}{\kern0pt}{\isasymlambda}{\isacharunderscore}{\kern0pt}\ {\isacharunderscore}{\kern0pt}{\isachardot}{\kern0pt}\ {\isacharbrackleft}{\kern0pt}{\isacharbrackright}{\kern0pt}{\isacharparenright}{\kern0pt}\ {\isasymnoteq}\ \isaconst{sri{\isacharunderscore}{\kern0pt}host{\isachardot}{\kern0pt}sri{\isacharunderscore}{\kern0pt}derives}\ {\isacharbraceleft}{\kern0pt}{\isadigit{1}}{\isadigit{0}}{\isacharbraceright}{\kern0pt}\ {\isacharparenleft}{\kern0pt}{\isasymlambda}{\isacharunderscore}{\kern0pt}{\isachardot}{\kern0pt}\ {\isadigit{1}}{\isacharparenright}{\kern0pt}\ \isaconst{sgst{\isacharunderscore}{\kern0pt}ante}\ {\isacharparenleft}{\kern0pt}\isaconst{sri{\isacharunderscore}{\kern0pt}tab{\isachardot}{\kern0pt}sgf{\isacharunderscore}{\kern0pt}gfix}\ {\isacharbraceleft}{\kern0pt}{\isadigit{1}}{\isadigit{0}}{\isacharbraceright}{\kern0pt}\ {\isacharparenleft}{\kern0pt}{\isasymlambda}{\isacharunderscore}{\kern0pt}{\isachardot}{\kern0pt}\ {\isadigit{1}}{\isacharparenright}{\kern0pt}{\isacharparenright}{\kern0pt}\ {\isacharparenleft}{\kern0pt}{\isasymlambda}{\isacharunderscore}{\kern0pt}\ {\isacharunderscore}{\kern0pt}{\isachardot}{\kern0pt}\ {\isacharbrackleft}{\kern0pt}{\isacharbrackright}{\kern0pt}{\isacharparenright}{\kern0pt}}%
}%
\SNIP{SIGA-Paper-Statements:thm:sgsi-rows-differ-noX-0}{%
\isakeywordONE{thm}\isamarkupfalse%
\ sgsi{\isacharunderscore}{\kern0pt}rows{\isacharunderscore}{\kern0pt}differ{\isacharunderscore}{\kern0pt}noX%
\isanewline%
}%
\SNIP{SIGA-Paper-Statements:thm:sgsi-rows-differ-noX-1}{%
\isa{\isaconst{sri{\isacharunderscore}{\kern0pt}host{\isachardot}{\kern0pt}sri{\isacharunderscore}{\kern0pt}derives}\ {\isacharbraceleft}{\kern0pt}{\isadigit{1}}{\isadigit{0}}{\isacharbraceright}{\kern0pt}\ {\isacharparenleft}{\kern0pt}{\isasymlambda}{\isacharunderscore}{\kern0pt}{\isachardot}{\kern0pt}\ {\isadigit{1}}{\isacharparenright}{\kern0pt}\ \isaconst{sgst{\isacharunderscore}{\kern0pt}ante}\ \isaconst{sgsi{\isacharunderscore}{\kern0pt}Xn}\ {\isacharparenleft}{\kern0pt}{\isasymlambda}{\isacharunderscore}{\kern0pt}\ {\isacharunderscore}{\kern0pt}{\isachardot}{\kern0pt}\ {\isacharbrackleft}{\kern0pt}{\isacharbrackright}{\kern0pt}{\isacharparenright}{\kern0pt}\ {\isasymnoteq}\ \isaconst{sri{\isacharunderscore}{\kern0pt}host{\isachardot}{\kern0pt}sri{\isacharunderscore}{\kern0pt}derives}\ {\isacharbraceleft}{\kern0pt}{\isadigit{1}}{\isadigit{0}}{\isacharbraceright}{\kern0pt}\ {\isacharparenleft}{\kern0pt}{\isasymlambda}{\isacharunderscore}{\kern0pt}{\isachardot}{\kern0pt}\ {\isadigit{1}}{\isacharparenright}{\kern0pt}\ \isaconst{sgst{\isacharunderscore}{\kern0pt}ante}\ \isaconst{sri{\isacharunderscore}{\kern0pt}noX}\ {\isacharparenleft}{\kern0pt}{\isasymlambda}{\isacharunderscore}{\kern0pt}\ {\isacharunderscore}{\kern0pt}{\isachardot}{\kern0pt}\ {\isacharbrackleft}{\kern0pt}{\isacharbrackright}{\kern0pt}{\isacharparenright}{\kern0pt}}%
}%
\SNIP{SIGA-Paper-Statements:thm:sgsi-F-iff-odd-noX-0}{%
\isakeywordONE{thm}\isamarkupfalse%
\ sgsi{\isacharunderscore}{\kern0pt}F{\isacharunderscore}{\kern0pt}iff{\isacharunderscore}{\kern0pt}odd{\isacharunderscore}{\kern0pt}noX%
\isanewline%
}%
\SNIP{SIGA-Paper-Statements:thm:sgsi-F-iff-odd-noX-1}{%
\isa{\isaconst{prf{\isacharunderscore}{\kern0pt}derives{\isachardot}{\kern0pt}entails}\ {\isacharparenleft}{\kern0pt}\isaconst{sri{\isacharunderscore}{\kern0pt}host{\isachardot}{\kern0pt}sri{\isacharunderscore}{\kern0pt}derives}\ {\isacharbraceleft}{\kern0pt}{\isadigit{1}}{\isadigit{0}}{\isacharbraceright}{\kern0pt}\ {\isacharparenleft}{\kern0pt}{\isasymlambda}{\isacharunderscore}{\kern0pt}{\isachardot}{\kern0pt}\ {\isadigit{1}}{\isacharparenright}{\kern0pt}\ \isaconst{sgst{\isacharunderscore}{\kern0pt}ante}\ \isaconst{sri{\isacharunderscore}{\kern0pt}noX}\ {\isacharparenleft}{\kern0pt}{\isasymlambda}{\isacharunderscore}{\kern0pt}\ {\isacharunderscore}{\kern0pt}{\isachardot}{\kern0pt}\ {\isacharbrackleft}{\kern0pt}{\isacharbrackright}{\kern0pt}{\isacharparenright}{\kern0pt}{\isacharparenright}{\kern0pt}\ {\isasymemptyset}\ {\isacharparenleft}{\kern0pt}\isaconst{sri{\isacharunderscore}{\kern0pt}tab{\isachardot}{\kern0pt}sri{\isacharunderscore}{\kern0pt}F}\ {\isadigit{1}}{\isadigit{0}}\ {\isacharbrackleft}{\kern0pt}\isactrlbold n\isavar{n}{\isacharbrackright}{\kern0pt}\ {\isacharparenleft}{\kern0pt}\isactrlbold {\isadigit{0}}\ \isactrlbold {\isacharequal}{\kern0pt}\ \isactrlbold n{\isadigit{1}}{\isacharparenright}{\kern0pt}{\isacharparenright}{\kern0pt}\ {\isacharequal}{\kern0pt}\ \isaconst{odd}\ \isavar{n}}%
}%
\SNIP{SIGA-Paper-Statements:thm:sgsi-bot-iff-even-noX-0}{%
\isakeywordONE{thm}\isamarkupfalse%
\ sgsi{\isacharunderscore}{\kern0pt}bot{\isacharunderscore}{\kern0pt}iff{\isacharunderscore}{\kern0pt}even{\isacharunderscore}{\kern0pt}noX%
\isanewline%
}%
\SNIP{SIGA-Paper-Statements:thm:sgsi-bot-iff-even-noX-1}{%
\isa{\isaconst{prf{\isacharunderscore}{\kern0pt}derives{\isachardot}{\kern0pt}entails}\ {\isacharparenleft}{\kern0pt}\isaconst{sri{\isacharunderscore}{\kern0pt}host{\isachardot}{\kern0pt}sri{\isacharunderscore}{\kern0pt}derives}\ {\isacharbraceleft}{\kern0pt}{\isadigit{1}}{\isadigit{0}}{\isacharbraceright}{\kern0pt}\ {\isacharparenleft}{\kern0pt}{\isasymlambda}{\isacharunderscore}{\kern0pt}{\isachardot}{\kern0pt}\ {\isadigit{1}}{\isacharparenright}{\kern0pt}\ \isaconst{sgst{\isacharunderscore}{\kern0pt}ante}\ \isaconst{sri{\isacharunderscore}{\kern0pt}noX}\ {\isacharparenleft}{\kern0pt}{\isasymlambda}{\isacharunderscore}{\kern0pt}\ {\isacharunderscore}{\kern0pt}{\isachardot}{\kern0pt}\ {\isacharbrackleft}{\kern0pt}{\isacharbrackright}{\kern0pt}{\isacharparenright}{\kern0pt}{\isacharparenright}{\kern0pt}\ {\isacharbraceleft}{\kern0pt}{\isacharbar}{\kern0pt}\isaconst{sri{\isacharunderscore}{\kern0pt}tab{\isachardot}{\kern0pt}sri{\isacharunderscore}{\kern0pt}F}\ {\isadigit{1}}{\isadigit{0}}\ {\isacharbrackleft}{\kern0pt}\isactrlbold n\isavar{n}{\isacharbrackright}{\kern0pt}\ {\isacharparenleft}{\kern0pt}\isactrlbold {\isadigit{0}}\ \isactrlbold {\isacharequal}{\kern0pt}\ \isactrlbold n{\isadigit{1}}{\isacharparenright}{\kern0pt}{\isacharbar}{\kern0pt}{\isacharbraceright}{\kern0pt}\ {\isacharparenleft}{\kern0pt}\isactrlbold {\isadigit{0}}\ \isactrlbold {\isacharequal}{\kern0pt}\ \isactrlbold n{\isadigit{1}}{\isacharparenright}{\kern0pt}\ {\isacharequal}{\kern0pt}\ \isaconst{even}\ \isavar{n}}%
}%
\SNIP{SIGA-Paper-Statements:thm:sgsi-odd-F-0}{%
\isakeywordONE{thm}\isamarkupfalse%
\ sgsi{\isacharunderscore}{\kern0pt}odd{\isacharunderscore}{\kern0pt}F%
\isanewline%
}%
\SNIP{SIGA-Paper-Statements:thm:sgsi-odd-F-1}{%
\isa{\isaconst{odd}\ \isavar{n}\ {\isasymLongrightarrow}\ \isaconst{prf{\isacharunderscore}{\kern0pt}derives{\isachardot}{\kern0pt}entails}\ {\isacharparenleft}{\kern0pt}\isaconst{sri{\isacharunderscore}{\kern0pt}host{\isachardot}{\kern0pt}sri{\isacharunderscore}{\kern0pt}derives}\ {\isacharbraceleft}{\kern0pt}{\isadigit{1}}{\isadigit{0}}{\isacharbraceright}{\kern0pt}\ {\isacharparenleft}{\kern0pt}{\isasymlambda}{\isacharunderscore}{\kern0pt}{\isachardot}{\kern0pt}\ {\isadigit{1}}{\isacharparenright}{\kern0pt}\ \isaconst{sgst{\isacharunderscore}{\kern0pt}ante}\ {\isacharparenleft}{\kern0pt}\isaconst{sri{\isacharunderscore}{\kern0pt}tab{\isachardot}{\kern0pt}sgf{\isacharunderscore}{\kern0pt}gfix}\ {\isacharbraceleft}{\kern0pt}{\isadigit{1}}{\isadigit{0}}{\isacharbraceright}{\kern0pt}\ {\isacharparenleft}{\kern0pt}{\isasymlambda}{\isacharunderscore}{\kern0pt}{\isachardot}{\kern0pt}\ {\isadigit{1}}{\isacharparenright}{\kern0pt}{\isacharparenright}{\kern0pt}\ {\isacharparenleft}{\kern0pt}{\isasymlambda}{\isacharunderscore}{\kern0pt}\ {\isacharunderscore}{\kern0pt}{\isachardot}{\kern0pt}\ {\isacharbrackleft}{\kern0pt}{\isacharbrackright}{\kern0pt}{\isacharparenright}{\kern0pt}{\isacharparenright}{\kern0pt}\ {\isasymemptyset}\ {\isacharparenleft}{\kern0pt}\isaconst{sri{\isacharunderscore}{\kern0pt}tab{\isachardot}{\kern0pt}sri{\isacharunderscore}{\kern0pt}F}\ {\isadigit{1}}{\isadigit{0}}\ {\isacharbrackleft}{\kern0pt}\isactrlbold n\isavar{n}{\isacharbrackright}{\kern0pt}\ {\isacharparenleft}{\kern0pt}\isactrlbold {\isadigit{0}}\ \isactrlbold {\isacharequal}{\kern0pt}\ \isactrlbold n{\isadigit{1}}{\isacharparenright}{\kern0pt}{\isacharparenright}{\kern0pt}}%
}%
\SNIP{SIGA-Paper-Statements:thm:sgsi-even-bot-0}{%
\isakeywordONE{thm}\isamarkupfalse%
\ sgsi{\isacharunderscore}{\kern0pt}even{\isacharunderscore}{\kern0pt}bot%
\isanewline%
}%
\SNIP{SIGA-Paper-Statements:thm:sgsi-even-bot-1}{%
\isa{\isaconst{even}\ \isavar{n}\ {\isasymLongrightarrow}\ \isaconst{prf{\isacharunderscore}{\kern0pt}derives{\isachardot}{\kern0pt}entails}\ {\isacharparenleft}{\kern0pt}\isaconst{sri{\isacharunderscore}{\kern0pt}host{\isachardot}{\kern0pt}sri{\isacharunderscore}{\kern0pt}derives}\ {\isacharbraceleft}{\kern0pt}{\isadigit{1}}{\isadigit{0}}{\isacharbraceright}{\kern0pt}\ {\isacharparenleft}{\kern0pt}{\isasymlambda}{\isacharunderscore}{\kern0pt}{\isachardot}{\kern0pt}\ {\isadigit{1}}{\isacharparenright}{\kern0pt}\ \isaconst{sgst{\isacharunderscore}{\kern0pt}ante}\ {\isacharparenleft}{\kern0pt}\isaconst{sri{\isacharunderscore}{\kern0pt}tab{\isachardot}{\kern0pt}sgf{\isacharunderscore}{\kern0pt}gfix}\ {\isacharbraceleft}{\kern0pt}{\isadigit{1}}{\isadigit{0}}{\isacharbraceright}{\kern0pt}\ {\isacharparenleft}{\kern0pt}{\isasymlambda}{\isacharunderscore}{\kern0pt}{\isachardot}{\kern0pt}\ {\isadigit{1}}{\isacharparenright}{\kern0pt}{\isacharparenright}{\kern0pt}\ {\isacharparenleft}{\kern0pt}{\isasymlambda}{\isacharunderscore}{\kern0pt}\ {\isacharunderscore}{\kern0pt}{\isachardot}{\kern0pt}\ {\isacharbrackleft}{\kern0pt}{\isacharbrackright}{\kern0pt}{\isacharparenright}{\kern0pt}{\isacharparenright}{\kern0pt}\ {\isacharbraceleft}{\kern0pt}{\isacharbar}{\kern0pt}\isaconst{sri{\isacharunderscore}{\kern0pt}tab{\isachardot}{\kern0pt}sri{\isacharunderscore}{\kern0pt}F}\ {\isadigit{1}}{\isadigit{0}}\ {\isacharbrackleft}{\kern0pt}\isactrlbold n\isavar{n}{\isacharbrackright}{\kern0pt}\ {\isacharparenleft}{\kern0pt}\isactrlbold {\isadigit{0}}\ \isactrlbold {\isacharequal}{\kern0pt}\ \isactrlbold n{\isadigit{1}}{\isacharparenright}{\kern0pt}{\isacharbar}{\kern0pt}{\isacharbraceright}{\kern0pt}\ {\isacharparenleft}{\kern0pt}\isactrlbold {\isadigit{0}}\ \isactrlbold {\isacharequal}{\kern0pt}\ \isactrlbold n{\isadigit{1}}{\isacharparenright}{\kern0pt}}%
}%
\SNIP{SIGA-Paper-Statements:thm:sgsi-dich-noX-0}{%
\isakeywordONE{thm}\isamarkupfalse%
\ sgsi{\isacharunderscore}{\kern0pt}dich{\isacharunderscore}{\kern0pt}noX%
\isanewline%
}%
\SNIP{SIGA-Paper-Statements:thm:sgsi-dich-noX-1}{%
\isa{\isaconst{prf{\isacharunderscore}{\kern0pt}derives{\isachardot}{\kern0pt}entails}\ {\isacharparenleft}{\kern0pt}\isaconst{sri{\isacharunderscore}{\kern0pt}host{\isachardot}{\kern0pt}sri{\isacharunderscore}{\kern0pt}derives}\ {\isacharbraceleft}{\kern0pt}{\isadigit{1}}{\isadigit{0}}{\isacharbraceright}{\kern0pt}\ {\isacharparenleft}{\kern0pt}{\isasymlambda}{\isacharunderscore}{\kern0pt}{\isachardot}{\kern0pt}\ {\isadigit{1}}{\isacharparenright}{\kern0pt}\ \isaconst{sgst{\isacharunderscore}{\kern0pt}ante}\ \isaconst{sri{\isacharunderscore}{\kern0pt}noX}\ {\isacharparenleft}{\kern0pt}{\isasymlambda}{\isacharunderscore}{\kern0pt}\ {\isacharunderscore}{\kern0pt}{\isachardot}{\kern0pt}\ {\isacharbrackleft}{\kern0pt}{\isacharbrackright}{\kern0pt}{\isacharparenright}{\kern0pt}{\isacharparenright}{\kern0pt}\ {\isacharbraceleft}{\kern0pt}{\isacharbar}{\kern0pt}\isaconst{trmVar}\ \isavar{i}\ \isactrlbold N{\isacharbar}{\kern0pt}{\isacharbraceright}{\kern0pt}\ {\isacharparenleft}{\kern0pt}\isaconst{sgst{\isacharunderscore}{\kern0pt}ante}\ {\isadigit{1}}{\isadigit{0}}\ {\isacharbrackleft}{\kern0pt}\isaconst{trmVar}\ \isavar{i}{\isacharbrackright}{\kern0pt}\ \isactrlbold {\isasymor}\ \isaconst{sri{\isacharunderscore}{\kern0pt}tab{\isachardot}{\kern0pt}sri{\isacharunderscore}{\kern0pt}F}\ {\isadigit{1}}{\isadigit{0}}\ {\isacharbrackleft}{\kern0pt}\isaconst{trmVar}\ \isavar{i}{\isacharbrackright}{\kern0pt}\ {\isacharparenleft}{\kern0pt}\isactrlbold {\isadigit{0}}\ \isactrlbold {\isacharequal}{\kern0pt}\ \isactrlbold n{\isadigit{1}}{\isacharparenright}{\kern0pt}{\isacharparenright}{\kern0pt}}%
}%
\SNIP{SIGA-Paper-Statements:thm:sgsi-lt-suc-0}{%
\isakeywordONE{thm}\isamarkupfalse%
\ sgsi{\isacharunderscore}{\kern0pt}lt{\isacharunderscore}{\kern0pt}suc%
\isanewline%
}%
\SNIP{SIGA-Paper-Statements:thm:sgsi-lt-suc-1}{%
\isa{{\isasymemptyset}\ {\isasymturnstile}\ \isaconst{sri{\isacharunderscore}{\kern0pt}ltR}\ \isactrlbold {\isasymcdot}\ {\isacharparenleft}{\kern0pt}\isactrlbold n\isavar{n}{\isacharparenright}{\kern0pt}\ \isactrlbold {\isasymcdot}\ {\isacharparenleft}{\kern0pt}\isactrlbold n\isaconst{Suc}\ \isavar{n}{\isacharparenright}{\kern0pt}}%
}%
\SNIP{SIGA-Paper-Statements:thm:sgsi-nante-def-0}{%
\isakeywordONE{thm}\isamarkupfalse%
\ sgsi{\isacharunderscore}{\kern0pt}nante{\isacharunderscore}{\kern0pt}def%
\isanewline%
}%
\SNIP{SIGA-Paper-Statements:thm:sgsi-nante-def-1}{%
\isa{\isaconst{sgsi{\isacharunderscore}{\kern0pt}nante}\ \isavar{k}\ \isavar{ts}\ {\isasymequiv}\ \isactrlbold A\ \isactrlbold {\isasymcdot}\ {\isacharparenleft}{\kern0pt}\isactrlbold {\isasymlambda}\isaconst{sgsi{\isacharunderscore}{\kern0pt}nbody}\ {\isacharparenleft}{\kern0pt}\isaconst{hd}\ \isavar{ts}{\isacharparenright}{\kern0pt}{\isacharparenright}{\kern0pt}}%
}%
\SNIP{SIGA-Paper-Statements:thm:sgsi-ngd-0}{%
\isakeywordONE{thm}\isamarkupfalse%
\ sgsi{\isacharunderscore}{\kern0pt}ngd%
\isanewline%
}%
\SNIP{SIGA-Paper-Statements:thm:sgsi-ngd-1}{%
\isa{\isaconst{sri{\isacharunderscore}{\kern0pt}gd}\ \isaconst{sri{\isacharunderscore}{\kern0pt}nlt}\ \isaconst{sri{\isacharunderscore}{\kern0pt}nR}\ {\isacharbraceleft}{\kern0pt}{\isadigit{1}}{\isadigit{0}}{\isacharbraceright}{\kern0pt}\ {\isacharparenleft}{\kern0pt}{\isasymlambda}{\isacharunderscore}{\kern0pt}{\isachardot}{\kern0pt}\ {\isadigit{0}}{\isacharparenright}{\kern0pt}\ {\isacharparenleft}{\kern0pt}{\isasymlambda}{\isacharunderscore}{\kern0pt}{\isachardot}{\kern0pt}\ {\isadigit{1}}{\isacharparenright}{\kern0pt}\ {\isadigit{0}}\ \isavar{{\isasymbeta}}\ {\isacharbraceleft}{\kern0pt}{\isacharbraceright}{\kern0pt}\ {\isacharbraceleft}{\kern0pt}{\isacharbraceright}{\kern0pt}\ {\isacharparenleft}{\kern0pt}\isaconst{sgsi{\isacharunderscore}{\kern0pt}nante}\ {\isadigit{1}}{\isadigit{0}}\ {\isacharbrackleft}{\kern0pt}\isactrlbold n\isavar{{\isasymbeta}}{\isacharbrackright}{\kern0pt}{\isacharparenright}{\kern0pt}}%
}%
\SNIP{SIGA-Paper-Statements:thm:sgsi-nsound-0}{%
\isakeywordONE{thm}\isamarkupfalse%
\ sgsi{\isacharunderscore}{\kern0pt}nsound%
\isanewline%
}%
\SNIP{SIGA-Paper-Statements:thm:sgsi-nsound-1}{%
\isa{\isaconst{sri{\isacharunderscore}{\kern0pt}sound}\ \isaconst{sri{\isacharunderscore}{\kern0pt}nlt}\ \isaconst{sri{\isacharunderscore}{\kern0pt}nR}\ {\isacharbraceleft}{\kern0pt}{\isadigit{1}}{\isadigit{0}}{\isacharbraceright}{\kern0pt}\ {\isacharparenleft}{\kern0pt}{\isasymlambda}{\isacharunderscore}{\kern0pt}{\isachardot}{\kern0pt}\ {\isadigit{1}}{\isacharparenright}{\kern0pt}\ {\isacharparenleft}{\kern0pt}{\isasymlambda}{\isacharunderscore}{\kern0pt}{\isachardot}{\kern0pt}\ {\isadigit{0}}{\isacharparenright}{\kern0pt}\ \isaconst{sgsi{\isacharunderscore}{\kern0pt}nante}\ \isaconst{sri{\isacharunderscore}{\kern0pt}noX}}%
}%
\SNIP{SIGA-Paper-Statements:thm:sgsi-nsound-gfix-0}{%
\isakeywordONE{thm}\isamarkupfalse%
\ sgsi{\isacharunderscore}{\kern0pt}nsound{\isacharunderscore}{\kern0pt}gfix%
\isanewline%
}%
\SNIP{SIGA-Paper-Statements:thm:sgsi-nsound-gfix-1}{%
\isa{\isaconst{sri{\isacharunderscore}{\kern0pt}sound}\ \isaconst{sri{\isacharunderscore}{\kern0pt}nlt}\ \isaconst{sri{\isacharunderscore}{\kern0pt}nR}\ {\isacharbraceleft}{\kern0pt}{\isadigit{1}}{\isadigit{0}}{\isacharbraceright}{\kern0pt}\ {\isacharparenleft}{\kern0pt}{\isasymlambda}{\isacharunderscore}{\kern0pt}{\isachardot}{\kern0pt}\ {\isadigit{1}}{\isacharparenright}{\kern0pt}\ {\isacharparenleft}{\kern0pt}{\isasymlambda}{\isacharunderscore}{\kern0pt}{\isachardot}{\kern0pt}\ {\isadigit{0}}{\isacharparenright}{\kern0pt}\ \isaconst{sgsi{\isacharunderscore}{\kern0pt}nante}\ {\isacharparenleft}{\kern0pt}\isaconst{sri{\isacharunderscore}{\kern0pt}tab{\isachardot}{\kern0pt}sgf{\isacharunderscore}{\kern0pt}gfix}\ {\isacharbraceleft}{\kern0pt}{\isadigit{1}}{\isadigit{0}}{\isacharbraceright}{\kern0pt}\ {\isacharparenleft}{\kern0pt}{\isasymlambda}{\isacharunderscore}{\kern0pt}{\isachardot}{\kern0pt}\ {\isadigit{1}}{\isacharparenright}{\kern0pt}{\isacharparenright}{\kern0pt}}%
}%
\SNIP{SIGA-Paper-Statements:context:sri-host+10-0}{%
\isakeywordONE{context}\isamarkupfalse%
\ sri{\isacharunderscore}{\kern0pt}host%
}%
\SNIP{SIGA-Paper-Statements:thm:sca-R1-host-0}{%
\isakeywordONE{thm}\isamarkupfalse%
\ sca{\isacharunderscore}{\kern0pt}R{\isadigit{1}}{\isacharunderscore}{\kern0pt}host%
\isanewline%
}%
\SNIP{SIGA-Paper-Statements:thm:sca-R1-host-1}{%
\isa{{\isasymlbrakk}\isavar{{\isasymDelta}}\ {\isasymturnstile}\ \isavar{t}\ \isactrlbold N{\isacharsemicolon}{\kern0pt}\ \isavar{{\isasymDelta}}\ {\isasymturnstile}\ \isactrlbold {\isasymnot}\isavar{t}\ \isactrlbold {\isacharequal}{\kern0pt}\ \isactrlbold {\isadigit{0}}{\isasymrbrakk}\ {\isasymLongrightarrow}\ \isavar{{\isasymDelta}}\ {\isasymturnstile}\ \isaconst{sca{\isacharunderscore}{\kern0pt}Q}\ \isactrlbold {\isasymcdot}\ {\isacharparenleft}{\kern0pt}\isactrlbold S\ \isavar{t}{\isacharparenright}{\kern0pt}\ \isactrlbold {\isasymcdot}\ \isavar{t}}%
}%
\SNIP{SIGA-Paper-Statements:thm:sca-R2-host-0}{%
\isakeywordONE{thm}\isamarkupfalse%
\ sca{\isacharunderscore}{\kern0pt}R{\isadigit{2}}{\isacharunderscore}{\kern0pt}host%
\isanewline%
}%
\SNIP{SIGA-Paper-Statements:thm:sca-R2-host-1}{%
\isa{{\isasymlbrakk}\isavar{{\isasymDelta}}\ {\isasymturnstile}\ \isactrlbold {\isasymnot}\isaconst{sca{\isacharunderscore}{\kern0pt}Q}\ \isactrlbold {\isasymcdot}\ \isavar{y}\ \isactrlbold {\isasymcdot}\ \isavar{t}{\isacharsemicolon}{\kern0pt}\ \isavar{{\isasymDelta}}\ {\isasymturnstile}\ \isactrlbold {\isasymnot}\isavar{t}\ \isactrlbold {\isacharequal}{\kern0pt}\ \isactrlbold {\isadigit{0}}{\isacharsemicolon}{\kern0pt}\ \isavar{{\isasymDelta}}\ {\isasymturnstile}\ \isavar{t}\ \isactrlbold N{\isacharsemicolon}{\kern0pt}\ \isavar{{\isasymDelta}}\ {\isasymturnstile}\ \isavar{y}\ \isactrlbold N{\isasymrbrakk}\ {\isasymLongrightarrow}\ \isavar{{\isasymDelta}}\ {\isasymturnstile}\ \isactrlbold {\isasymnot}\isaconst{sca{\isacharunderscore}{\kern0pt}Q}\ \isactrlbold {\isasymcdot}\ \isavar{y}\ \isactrlbold {\isasymcdot}\ {\isacharparenleft}{\kern0pt}\isactrlbold S\ \isavar{t}{\isacharparenright}{\kern0pt}}%
}%
\SNIP{SIGA-Paper-Statements:thm:sri-ir-E-0}{%
\isakeywordONE{thm}\isamarkupfalse%
\ sri{\isacharunderscore}{\kern0pt}ir{\isacharunderscore}{\kern0pt}E%
\isanewline%
}%
\SNIP{SIGA-Paper-Statements:thm:sri-ir-E-1}{%
\isa{{\isasymlbrakk}\isavar{k}\ {\isasymin}\ \isafree{E}{\isacharsemicolon}{\kern0pt}\ \isaconst{length}\ \isavar{ts}\ {\isacharequal}{\kern0pt}\ \isafree{ar}\ \isavar{k}{\isacharsemicolon}{\kern0pt}\ \isavar{{\isasymGamma}}\ {\isasymturnstile}\ \isaconst{sri{\isacharunderscore}{\kern0pt}F}\ \isavar{k}\ \isavar{ts}\ \isavar{b}{\isacharsemicolon}{\kern0pt}\ \isavar{{\isasymGamma}}\ {\isasymturnstile}\ \isafree{ante}\ \isavar{k}\ \isavar{ts}{\isasymrbrakk}\ {\isasymLongrightarrow}\ \isavar{{\isasymGamma}}\ {\isasymturnstile}\ \isavar{b}}%
}%
\SNIP{SIGA-Paper-Statements:context:sri-host0+5-0}{%
\isakeywordONE{context}\isamarkupfalse%
\ sri{\isacharunderscore}{\kern0pt}host{\isadigit{0}}%
}%
\SNIP{SIGA-Paper-Statements:thm:sca-Ypos-0}{%
\isakeywordONE{thm}\isamarkupfalse%
\ sca{\isacharunderscore}{\kern0pt}Ypos%
\isanewline%
}%
\SNIP{SIGA-Paper-Statements:thm:sca-Ypos-1}{%
\isa{{\isasymlbrakk}{\isadigit{1}}{\isadigit{0}}\ {\isasymin}\ \isafree{E}{\isacharsemicolon}{\kern0pt}\ \isafree{ar}\ {\isadigit{1}}{\isadigit{0}}\ {\isacharequal}{\kern0pt}\ {\isadigit{1}}{\isacharsemicolon}{\kern0pt}\ {\isasymAnd}\isabound{u}{\isachardot}{\kern0pt}\ \isafree{ante}\ {\isadigit{1}}{\isadigit{0}}\ {\isacharbrackleft}{\kern0pt}\isabound{u}{\isacharbrackright}{\kern0pt}\ {\isacharequal}{\kern0pt}\ \isaconst{sca{\isacharunderscore}{\kern0pt}ante}\ {\isadigit{1}}{\isadigit{0}}\ {\isacharbrackleft}{\kern0pt}\isabound{u}{\isacharbrackright}{\kern0pt}{\isacharsemicolon}{\kern0pt}\ \isaconst{wfcW}\ {\isacharparenleft}{\kern0pt}\isaconst{wftx}\ \isafree{E}{\isacharparenright}{\kern0pt}\ \isavar{{\isasymDelta}}{\isacharsemicolon}{\kern0pt}\ \isavar{{\isasymDelta}}\ {\isasymturnstile}\ \isavar{t}\ \isactrlbold N{\isacharsemicolon}{\kern0pt}\ \isavar{{\isasymDelta}}\ {\isasymturnstile}\ \isactrlbold {\isasymnot}\isavar{t}\ \isactrlbold {\isacharequal}{\kern0pt}\ \isactrlbold {\isadigit{0}}{\isasymrbrakk}\ {\isasymLongrightarrow}\ \isavar{{\isasymDelta}}\ {\isasymturnstile}\ \isaconst{sri{\isacharunderscore}{\kern0pt}F}\ {\isadigit{1}}{\isadigit{0}}\ {\isacharbrackleft}{\kern0pt}\isavar{t}{\isacharbrackright}{\kern0pt}\ {\isacharparenleft}{\kern0pt}\isactrlbold {\isadigit{0}}\ \isactrlbold {\isacharequal}{\kern0pt}\ \isactrlbold n{\isadigit{1}}{\isacharparenright}{\kern0pt}}%
}%
\SNIP{SIGA-Paper-Statements:thm:sca-host-bot-0}{%
\isakeywordONE{thm}\isamarkupfalse%
\ sca{\isacharunderscore}{\kern0pt}host{\isacharunderscore}{\kern0pt}bot%
\isanewline%
}%
\SNIP{SIGA-Paper-Statements:thm:sca-host-bot-1}{%
\isa{{\isasymlbrakk}{\isadigit{1}}{\isadigit{0}}\ {\isasymin}\ \isafree{E}{\isacharsemicolon}{\kern0pt}\ \isafree{ar}\ {\isadigit{1}}{\isadigit{0}}\ {\isacharequal}{\kern0pt}\ {\isadigit{1}}{\isacharsemicolon}{\kern0pt}\ {\isasymAnd}\isabound{u}{\isachardot}{\kern0pt}\ \isafree{ante}\ {\isadigit{1}}{\isadigit{0}}\ {\isacharbrackleft}{\kern0pt}\isabound{u}{\isacharbrackright}{\kern0pt}\ {\isacharequal}{\kern0pt}\ \isaconst{sca{\isacharunderscore}{\kern0pt}ante}\ {\isadigit{1}}{\isadigit{0}}\ {\isacharbrackleft}{\kern0pt}\isabound{u}{\isacharbrackright}{\kern0pt}{\isasymrbrakk}\ {\isasymLongrightarrow}\ {\isasymemptyset}\ {\isasymturnstile}\ \isactrlbold {\isadigit{0}}\ \isactrlbold {\isacharequal}{\kern0pt}\ \isactrlbold n{\isadigit{1}}}%
}%
\SNIP{SIGA-Paper-Statements:thm:sgst-A0-0}{%
\isakeywordONE{thm}\isamarkupfalse%
\ sgst{\isacharunderscore}{\kern0pt}A{\isadigit{0}}%
\isanewline%
}%
\SNIP{SIGA-Paper-Statements:thm:sgst-A0-1}{%
\isa{{\isasymlbrakk}{\isadigit{1}}{\isadigit{0}}\ {\isasymin}\ \isafree{E}{\isacharsemicolon}{\kern0pt}\ \isaconst{wfcW}\ {\isacharparenleft}{\kern0pt}\isaconst{wftx}\ \isafree{E}{\isacharparenright}{\kern0pt}\ \isavar{{\isasymDelta}}{\isasymrbrakk}\ {\isasymLongrightarrow}\ \isavar{{\isasymDelta}}\ {\isasymturnstile}\ \isaconst{sgst{\isacharunderscore}{\kern0pt}ante}\ {\isadigit{1}}{\isadigit{0}}\ {\isacharbrackleft}{\kern0pt}\isactrlbold {\isadigit{0}}{\isacharbrackright}{\kern0pt}}%
}%
\SNIP{SIGA-Paper-Statements:thm:sgst-E0-0}{%
\isakeywordONE{thm}\isamarkupfalse%
\ sgst{\isacharunderscore}{\kern0pt}E{\isadigit{0}}%
\isanewline%
}%
\SNIP{SIGA-Paper-Statements:thm:sgst-E0-1}{%
\isa{{\isasymlbrakk}{\isadigit{1}}{\isadigit{0}}\ {\isasymin}\ \isafree{E}{\isacharsemicolon}{\kern0pt}\ \isafree{ar}\ {\isadigit{1}}{\isadigit{0}}\ {\isacharequal}{\kern0pt}\ {\isadigit{1}}{\isacharsemicolon}{\kern0pt}\ {\isasymAnd}\isabound{u}{\isachardot}{\kern0pt}\ \isafree{ante}\ {\isadigit{1}}{\isadigit{0}}\ {\isacharbrackleft}{\kern0pt}\isabound{u}{\isacharbrackright}{\kern0pt}\ {\isacharequal}{\kern0pt}\ \isaconst{sgst{\isacharunderscore}{\kern0pt}ante}\ {\isadigit{1}}{\isadigit{0}}\ {\isacharbrackleft}{\kern0pt}\isabound{u}{\isacharbrackright}{\kern0pt}{\isacharsemicolon}{\kern0pt}\ \isaconst{wfcW}\ {\isacharparenleft}{\kern0pt}\isaconst{wftx}\ \isafree{E}{\isacharparenright}{\kern0pt}\ \isavar{{\isasymDelta}}{\isacharsemicolon}{\kern0pt}\ \isavar{{\isasymDelta}}\ {\isasymturnstile}\ \isaconst{sri{\isacharunderscore}{\kern0pt}F}\ {\isadigit{1}}{\isadigit{0}}\ {\isacharbrackleft}{\kern0pt}\isactrlbold {\isadigit{0}}{\isacharbrackright}{\kern0pt}\ {\isacharparenleft}{\kern0pt}\isactrlbold {\isadigit{0}}\ \isactrlbold {\isacharequal}{\kern0pt}\ \isactrlbold n{\isadigit{1}}{\isacharparenright}{\kern0pt}{\isasymrbrakk}\ {\isasymLongrightarrow}\ \isavar{{\isasymDelta}}\ {\isasymturnstile}\ \isactrlbold {\isadigit{0}}\ \isactrlbold {\isacharequal}{\kern0pt}\ \isactrlbold n{\isadigit{1}}}%
}%
\SNIP{SIGA-Paper-Statements:thm:sgst-I1-0}{%
\isakeywordONE{thm}\isamarkupfalse%
\ sgst{\isacharunderscore}{\kern0pt}I{\isadigit{1}}%
\isanewline%
}%
\SNIP{SIGA-Paper-Statements:thm:sgst-I1-1}{%
\isa{{\isasymlbrakk}{\isadigit{1}}{\isadigit{0}}\ {\isasymin}\ \isafree{E}{\isacharsemicolon}{\kern0pt}\ \isafree{ar}\ {\isadigit{1}}{\isadigit{0}}\ {\isacharequal}{\kern0pt}\ {\isadigit{1}}{\isacharsemicolon}{\kern0pt}\ {\isasymAnd}\isabound{u}{\isachardot}{\kern0pt}\ \isafree{ante}\ {\isadigit{1}}{\isadigit{0}}\ {\isacharbrackleft}{\kern0pt}\isabound{u}{\isacharbrackright}{\kern0pt}\ {\isacharequal}{\kern0pt}\ \isaconst{sgst{\isacharunderscore}{\kern0pt}ante}\ {\isadigit{1}}{\isadigit{0}}\ {\isacharbrackleft}{\kern0pt}\isabound{u}{\isacharbrackright}{\kern0pt}{\isacharsemicolon}{\kern0pt}\ \isaconst{wfcW}\ {\isacharparenleft}{\kern0pt}\isaconst{wftx}\ \isafree{E}{\isacharparenright}{\kern0pt}\ \isavar{{\isasymDelta}}{\isasymrbrakk}\ {\isasymLongrightarrow}\ \isavar{{\isasymDelta}}\ {\isasymturnstile}\ \isaconst{sri{\isacharunderscore}{\kern0pt}F}\ {\isadigit{1}}{\isadigit{0}}\ {\isacharbrackleft}{\kern0pt}\isactrlbold n{\isadigit{1}}{\isacharbrackright}{\kern0pt}\ {\isacharparenleft}{\kern0pt}\isactrlbold {\isadigit{0}}\ \isactrlbold {\isacharequal}{\kern0pt}\ \isactrlbold n{\isadigit{1}}{\isacharparenright}{\kern0pt}}%
}%
\SNIP{SIGA-Paper-Statements:thm:sgsi-I-suc-0}{%
\isakeywordONE{thm}\isamarkupfalse%
\ sgsi{\isacharunderscore}{\kern0pt}I{\isacharunderscore}{\kern0pt}suc%
\isanewline%
}%
\SNIP{SIGA-Paper-Statements:thm:sgsi-I-suc-1}{%
\isa{{\isasymlbrakk}{\isadigit{1}}{\isadigit{0}}\ {\isasymin}\ \isafree{E}{\isacharsemicolon}{\kern0pt}\ \isafree{ar}\ {\isadigit{1}}{\isadigit{0}}\ {\isacharequal}{\kern0pt}\ {\isadigit{1}}{\isacharsemicolon}{\kern0pt}\ {\isasymAnd}\isabound{u}{\isachardot}{\kern0pt}\ \isafree{ante}\ {\isadigit{1}}{\isadigit{0}}\ {\isacharbrackleft}{\kern0pt}\isabound{u}{\isacharbrackright}{\kern0pt}\ {\isacharequal}{\kern0pt}\ \isaconst{sgst{\isacharunderscore}{\kern0pt}ante}\ {\isadigit{1}}{\isadigit{0}}\ {\isacharbrackleft}{\kern0pt}\isabound{u}{\isacharbrackright}{\kern0pt}{\isacharsemicolon}{\kern0pt}\ \isaconst{wfcW}\ {\isacharparenleft}{\kern0pt}\isaconst{wftx}\ \isafree{E}{\isacharparenright}{\kern0pt}\ \isavar{{\isasymDelta}}{\isacharsemicolon}{\kern0pt}\ {\isasymAnd}\isabound{{\isasymDelta}{\isacharprime}{\kern0pt}}{\isachardot}{\kern0pt}\ \isaconst{wfcW}\ {\isacharparenleft}{\kern0pt}\isaconst{wftx}\ \isafree{E}{\isacharparenright}{\kern0pt}\ \isabound{{\isasymDelta}{\isacharprime}{\kern0pt}}\ {\isasymLongrightarrow}\ \isabound{{\isasymDelta}{\isacharprime}{\kern0pt}}\ {\isasymturnstile}\ \isaconst{sgst{\isacharunderscore}{\kern0pt}ante}\ {\isadigit{1}}{\isadigit{0}}\ {\isacharbrackleft}{\kern0pt}\isactrlbold n\isavar{n}{\isacharbrackright}{\kern0pt}{\isasymrbrakk}\ {\isasymLongrightarrow}\ \isavar{{\isasymDelta}}\ {\isasymturnstile}\ \isaconst{sri{\isacharunderscore}{\kern0pt}F}\ {\isadigit{1}}{\isadigit{0}}\ {\isacharbrackleft}{\kern0pt}\isactrlbold n\isaconst{Suc}\ \isavar{n}{\isacharbrackright}{\kern0pt}\ {\isacharparenleft}{\kern0pt}\isactrlbold {\isadigit{0}}\ \isactrlbold {\isacharequal}{\kern0pt}\ \isactrlbold n{\isadigit{1}}{\isacharparenright}{\kern0pt}}%
}%
\SNIP{SIGA-Paper-Statements:thm:sgsi-A-suc-0}{%
\isakeywordONE{thm}\isamarkupfalse%
\ sgsi{\isacharunderscore}{\kern0pt}A{\isacharunderscore}{\kern0pt}suc%
\isanewline%
}%
\SNIP{SIGA-Paper-Statements:thm:sgsi-A-suc-1}{%
\isa{{\isasymlbrakk}{\isadigit{1}}{\isadigit{0}}\ {\isasymin}\ \isafree{E}{\isacharsemicolon}{\kern0pt}\ \isaconst{wfcW}\ {\isacharparenleft}{\kern0pt}\isaconst{wftx}\ \isafree{E}{\isacharparenright}{\kern0pt}\ \isavar{{\isasymDelta}}{\isacharsemicolon}{\kern0pt}\ {\isasymAnd}\isabound{{\isasymDelta}{\isacharprime}{\kern0pt}}{\isachardot}{\kern0pt}\ \isaconst{wfcW}\ {\isacharparenleft}{\kern0pt}\isaconst{wftx}\ \isafree{E}{\isacharparenright}{\kern0pt}\ \isabound{{\isasymDelta}{\isacharprime}{\kern0pt}}\ {\isasymLongrightarrow}\ \isabound{{\isasymDelta}{\isacharprime}{\kern0pt}}\ {\isasymturnstile}\ \isaconst{sri{\isacharunderscore}{\kern0pt}F}\ {\isadigit{1}}{\isadigit{0}}\ {\isacharbrackleft}{\kern0pt}\isactrlbold n\isavar{n}{\isacharbrackright}{\kern0pt}\ {\isacharparenleft}{\kern0pt}\isactrlbold {\isadigit{0}}\ \isactrlbold {\isacharequal}{\kern0pt}\ \isactrlbold n{\isadigit{1}}{\isacharparenright}{\kern0pt}{\isasymrbrakk}\ {\isasymLongrightarrow}\ \isavar{{\isasymDelta}}\ {\isasymturnstile}\ \isaconst{sgst{\isacharunderscore}{\kern0pt}ante}\ {\isadigit{1}}{\isadigit{0}}\ {\isacharbrackleft}{\kern0pt}\isactrlbold n\isaconst{Suc}\ \isavar{n}{\isacharbrackright}{\kern0pt}}%
}%
\SNIP{SIGA-Paper-Statements:thm:sgsi-excl-0}{%
\isakeywordONE{thm}\isamarkupfalse%
\ sgsi{\isacharunderscore}{\kern0pt}excl%
\isanewline%
}%
\SNIP{SIGA-Paper-Statements:thm:sgsi-excl-1}{%
\isa{{\isasymlbrakk}{\isadigit{1}}{\isadigit{0}}\ {\isasymin}\ \isafree{E}{\isacharsemicolon}{\kern0pt}\ \isafree{ar}\ {\isadigit{1}}{\isadigit{0}}\ {\isacharequal}{\kern0pt}\ {\isadigit{1}}{\isacharsemicolon}{\kern0pt}\ {\isasymAnd}\isabound{u}{\isachardot}{\kern0pt}\ \isafree{ante}\ {\isadigit{1}}{\isadigit{0}}\ {\isacharbrackleft}{\kern0pt}\isabound{u}{\isacharbrackright}{\kern0pt}\ {\isacharequal}{\kern0pt}\ \isaconst{sgst{\isacharunderscore}{\kern0pt}ante}\ {\isadigit{1}}{\isadigit{0}}\ {\isacharbrackleft}{\kern0pt}\isabound{u}{\isacharbrackright}{\kern0pt}{\isacharsemicolon}{\kern0pt}\ \isavar{{\isasymDelta}}\ {\isasymturnstile}\ \isaconst{sgst{\isacharunderscore}{\kern0pt}ante}\ {\isadigit{1}}{\isadigit{0}}\ {\isacharbrackleft}{\kern0pt}\isavar{t}{\isacharbrackright}{\kern0pt}{\isacharsemicolon}{\kern0pt}\ \isavar{{\isasymDelta}}\ {\isasymturnstile}\ \isaconst{sri{\isacharunderscore}{\kern0pt}F}\ {\isadigit{1}}{\isadigit{0}}\ {\isacharbrackleft}{\kern0pt}\isavar{t}{\isacharbrackright}{\kern0pt}\ {\isacharparenleft}{\kern0pt}\isactrlbold {\isadigit{0}}\ \isactrlbold {\isacharequal}{\kern0pt}\ \isactrlbold n{\isadigit{1}}{\isacharparenright}{\kern0pt}{\isasymrbrakk}\ {\isasymLongrightarrow}\ \isavar{{\isasymDelta}}\ {\isasymturnstile}\ \isactrlbold {\isadigit{0}}\ \isactrlbold {\isacharequal}{\kern0pt}\ \isactrlbold n{\isadigit{1}}}%
}%
\SNIP{SIGA-Paper-Statements:thm:sgsi-par-gen-0}{%
\isakeywordONE{thm}\isamarkupfalse%
\ sgsi{\isacharunderscore}{\kern0pt}par{\isacharunderscore}{\kern0pt}gen%
\isanewline%
}%
\SNIP{SIGA-Paper-Statements:thm:sgsi-par-gen-1}{%
\isa{{\isasymlbrakk}{\isadigit{1}}{\isadigit{0}}\ {\isasymin}\ \isafree{E}{\isacharsemicolon}{\kern0pt}\ \isafree{ar}\ {\isadigit{1}}{\isadigit{0}}\ {\isacharequal}{\kern0pt}\ {\isadigit{1}}{\isacharsemicolon}{\kern0pt}\ {\isasymAnd}\isabound{u}{\isachardot}{\kern0pt}\ \isafree{ante}\ {\isadigit{1}}{\isadigit{0}}\ {\isacharbrackleft}{\kern0pt}\isabound{u}{\isacharbrackright}{\kern0pt}\ {\isacharequal}{\kern0pt}\ \isaconst{sgst{\isacharunderscore}{\kern0pt}ante}\ {\isadigit{1}}{\isadigit{0}}\ {\isacharbrackleft}{\kern0pt}\isabound{u}{\isacharbrackright}{\kern0pt}{\isacharsemicolon}{\kern0pt}\ \isaconst{wfcW}\ {\isacharparenleft}{\kern0pt}\isaconst{wftx}\ \isafree{E}{\isacharparenright}{\kern0pt}\ \isavar{{\isasymDelta}}{\isasymrbrakk}\ {\isasymLongrightarrow}\ {\isacharparenleft}{\kern0pt}\isaconst{even}\ \isavar{n}\ {\isasymlongrightarrow}\ \isavar{{\isasymDelta}}\ {\isasymturnstile}\ \isaconst{sgst{\isacharunderscore}{\kern0pt}ante}\ {\isadigit{1}}{\isadigit{0}}\ {\isacharbrackleft}{\kern0pt}\isactrlbold n\isavar{n}{\isacharbrackright}{\kern0pt}{\isacharparenright}{\kern0pt}\ {\isasymand}\ {\isacharparenleft}{\kern0pt}\isaconst{odd}\ \isavar{n}\ {\isasymlongrightarrow}\ \isavar{{\isasymDelta}}\ {\isasymturnstile}\ \isaconst{sri{\isacharunderscore}{\kern0pt}F}\ {\isadigit{1}}{\isadigit{0}}\ {\isacharbrackleft}{\kern0pt}\isactrlbold n\isavar{n}{\isacharbrackright}{\kern0pt}\ {\isacharparenleft}{\kern0pt}\isactrlbold {\isadigit{0}}\ \isactrlbold {\isacharequal}{\kern0pt}\ \isactrlbold n{\isadigit{1}}{\isacharparenright}{\kern0pt}{\isacharparenright}{\kern0pt}}%
}%
\SNIP{SIGA-Paper-Statements:thm:sgsi-iff-gen-0}{%
\isakeywordONE{thm}\isamarkupfalse%
\ sgsi{\isacharunderscore}{\kern0pt}iff{\isacharunderscore}{\kern0pt}gen%
\isanewline%
}%
\SNIP{SIGA-Paper-Statements:thm:sgsi-iff-gen-1}{%
\isa{{\isasymlbrakk}{\isadigit{1}}{\isadigit{0}}\ {\isasymin}\ \isafree{E}{\isacharsemicolon}{\kern0pt}\ \isafree{ar}\ {\isadigit{1}}{\isadigit{0}}\ {\isacharequal}{\kern0pt}\ {\isadigit{1}}{\isacharsemicolon}{\kern0pt}\ {\isasymAnd}\isabound{u}{\isachardot}{\kern0pt}\ \isafree{ante}\ {\isadigit{1}}{\isadigit{0}}\ {\isacharbrackleft}{\kern0pt}\isabound{u}{\isacharbrackright}{\kern0pt}\ {\isacharequal}{\kern0pt}\ \isaconst{sgst{\isacharunderscore}{\kern0pt}ante}\ {\isadigit{1}}{\isadigit{0}}\ {\isacharbrackleft}{\kern0pt}\isabound{u}{\isacharbrackright}{\kern0pt}{\isacharsemicolon}{\kern0pt}\ {\isasymnot}\ {\isasymemptyset}\ {\isasymturnstile}\ \isactrlbold {\isadigit{0}}\ \isactrlbold {\isacharequal}{\kern0pt}\ \isactrlbold n{\isadigit{1}}{\isasymrbrakk}\ {\isasymLongrightarrow}\ {\isacharparenleft}{\kern0pt}{\isasymemptyset}\ {\isasymturnstile}\ \isaconst{sri{\isacharunderscore}{\kern0pt}F}\ {\isadigit{1}}{\isadigit{0}}\ {\isacharbrackleft}{\kern0pt}\isactrlbold n\isavar{n}{\isacharbrackright}{\kern0pt}\ {\isacharparenleft}{\kern0pt}\isactrlbold {\isadigit{0}}\ \isactrlbold {\isacharequal}{\kern0pt}\ \isactrlbold n{\isadigit{1}}{\isacharparenright}{\kern0pt}{\isacharparenright}{\kern0pt}\ {\isacharequal}{\kern0pt}\ \isaconst{odd}\ \isavar{n}\isasep\isanewline
}%
\SNIP{SIGA-Paper-Statements:thm:sgsi-iff-gen-2}{%
{\isasymlbrakk}{\isadigit{1}}{\isadigit{0}}\ {\isasymin}\ \isafree{E}{\isacharsemicolon}{\kern0pt}\ \isafree{ar}\ {\isadigit{1}}{\isadigit{0}}\ {\isacharequal}{\kern0pt}\ {\isadigit{1}}{\isacharsemicolon}{\kern0pt}\ {\isasymAnd}\isabound{u}{\isachardot}{\kern0pt}\ \isafree{ante}\ {\isadigit{1}}{\isadigit{0}}\ {\isacharbrackleft}{\kern0pt}\isabound{u}{\isacharbrackright}{\kern0pt}\ {\isacharequal}{\kern0pt}\ \isaconst{sgst{\isacharunderscore}{\kern0pt}ante}\ {\isadigit{1}}{\isadigit{0}}\ {\isacharbrackleft}{\kern0pt}\isabound{u}{\isacharbrackright}{\kern0pt}{\isacharsemicolon}{\kern0pt}\ {\isasymnot}\ {\isasymemptyset}\ {\isasymturnstile}\ \isactrlbold {\isadigit{0}}\ \isactrlbold {\isacharequal}{\kern0pt}\ \isactrlbold n{\isadigit{1}}{\isasymrbrakk}\ {\isasymLongrightarrow}\ {\isacharparenleft}{\kern0pt}{\isacharbraceleft}{\kern0pt}{\isacharbar}{\kern0pt}\isaconst{sri{\isacharunderscore}{\kern0pt}F}\ {\isadigit{1}}{\isadigit{0}}\ {\isacharbrackleft}{\kern0pt}\isactrlbold n\isavar{n}{\isacharbrackright}{\kern0pt}\ {\isacharparenleft}{\kern0pt}\isactrlbold {\isadigit{0}}\ \isactrlbold {\isacharequal}{\kern0pt}\ \isactrlbold n{\isadigit{1}}{\isacharparenright}{\kern0pt}{\isacharbar}{\kern0pt}{\isacharbraceright}{\kern0pt}\ {\isasymturnstile}\ \isactrlbold {\isadigit{0}}\ \isactrlbold {\isacharequal}{\kern0pt}\ \isactrlbold n{\isadigit{1}}{\isacharparenright}{\kern0pt}\ {\isacharequal}{\kern0pt}\ \isaconst{even}\ \isavar{n}}%
}%
\SNIP{SIGA-Paper-Statements:thm:sgsi-from-F1-gen-0}{%
\isakeywordONE{thm}\isamarkupfalse%
\ sgsi{\isacharunderscore}{\kern0pt}from{\isacharunderscore}{\kern0pt}F{\isadigit{1}}{\isacharunderscore}{\kern0pt}gen%
\isanewline%
}%
\SNIP{SIGA-Paper-Statements:thm:sgsi-from-F1-gen-1}{%
\isa{{\isasymlbrakk}{\isasymAnd}\isabound{P}\ \isabound{{\isasymGamma}}\ \isabound{c}{\isachardot}{\kern0pt}\ \isaconst{sgsi{\isacharunderscore}{\kern0pt}ind}\ \isabound{P}\ \isabound{{\isasymGamma}}\ \isabound{c}\ {\isasymLongrightarrow}\ \isafree{X}\ \isabound{P}\ \isabound{{\isasymGamma}}\ \isabound{c}{\isacharsemicolon}{\kern0pt}\ {\isadigit{1}}{\isadigit{0}}\ {\isasymin}\ \isafree{E}{\isasymrbrakk}\ {\isasymLongrightarrow}\ {\isacharbraceleft}{\kern0pt}{\isacharbar}{\kern0pt}\isaconst{sri{\isacharunderscore}{\kern0pt}F}\ {\isadigit{1}}{\isadigit{0}}\ {\isacharbrackleft}{\kern0pt}\isactrlbold n{\isadigit{1}}{\isacharbrackright}{\kern0pt}\ {\isacharparenleft}{\kern0pt}\isactrlbold {\isadigit{0}}\ \isactrlbold {\isacharequal}{\kern0pt}\ \isactrlbold n{\isadigit{1}}{\isacharparenright}{\kern0pt}{\isacharbar}{\kern0pt}{\isacharbraceright}{\kern0pt}\ {\isasymturnstile}\ \isactrlbold {\isadigit{0}}\ \isactrlbold {\isacharequal}{\kern0pt}\ \isactrlbold n{\isadigit{1}}}%
}%
\SNIP{SIGA-Paper-Statements:thm:sgsi-ext-bot-gen-0}{%
\isakeywordONE{thm}\isamarkupfalse%
\ sgsi{\isacharunderscore}{\kern0pt}ext{\isacharunderscore}{\kern0pt}bot{\isacharunderscore}{\kern0pt}gen%
\isanewline%
}%
\SNIP{SIGA-Paper-Statements:thm:sgsi-ext-bot-gen-1}{%
\isa{{\isasymlbrakk}{\isasymAnd}\isabound{P}\ \isabound{{\isasymGamma}}\ \isabound{c}{\isachardot}{\kern0pt}\ \isaconst{sgsi{\isacharunderscore}{\kern0pt}ind}\ \isabound{P}\ \isabound{{\isasymGamma}}\ \isabound{c}\ {\isasymLongrightarrow}\ \isafree{X}\ \isabound{P}\ \isabound{{\isasymGamma}}\ \isabound{c}{\isacharsemicolon}{\kern0pt}\ {\isadigit{1}}{\isadigit{0}}\ {\isasymin}\ \isafree{E}{\isacharsemicolon}{\kern0pt}\ \isafree{ar}\ {\isadigit{1}}{\isadigit{0}}\ {\isacharequal}{\kern0pt}\ {\isadigit{1}}{\isacharsemicolon}{\kern0pt}\ {\isasymAnd}\isabound{u}{\isachardot}{\kern0pt}\ \isafree{ante}\ {\isadigit{1}}{\isadigit{0}}\ {\isacharbrackleft}{\kern0pt}\isabound{u}{\isacharbrackright}{\kern0pt}\ {\isacharequal}{\kern0pt}\ \isaconst{sgst{\isacharunderscore}{\kern0pt}ante}\ {\isadigit{1}}{\isadigit{0}}\ {\isacharbrackleft}{\kern0pt}\isabound{u}{\isacharbrackright}{\kern0pt}{\isasymrbrakk}\ {\isasymLongrightarrow}\ {\isasymemptyset}\ {\isasymturnstile}\ \isactrlbold {\isadigit{0}}\ \isactrlbold {\isacharequal}{\kern0pt}\ \isactrlbold n{\isadigit{1}}}%
}%
\SNIP{SIGA-Paper-Statements:thm:sgsi-F0-bot-row-0}{%
\isakeywordONE{thm}\isamarkupfalse%
\ sgsi{\isacharunderscore}{\kern0pt}F{\isadigit{0}}{\isacharunderscore}{\kern0pt}bot{\isacharunderscore}{\kern0pt}row%
\isanewline%
}%
\SNIP{SIGA-Paper-Statements:thm:sgsi-F0-bot-row-1}{%
\isa{{\isasymlbrakk}{\isasymAnd}\isabound{P}\ \isabound{{\isasymGamma}}\ \isabound{c}{\isachardot}{\kern0pt}\ \isaconst{sgsi{\isacharunderscore}{\kern0pt}ind}\ \isabound{P}\ \isabound{{\isasymGamma}}\ \isabound{c}\ {\isasymLongrightarrow}\ \isafree{X}\ \isabound{P}\ \isabound{{\isasymGamma}}\ \isabound{c}{\isacharsemicolon}{\kern0pt}\ \isavar{{\isasymDelta}}\ {\isasymturnstile}\ \isaconst{sri{\isacharunderscore}{\kern0pt}F}\ {\isadigit{1}}{\isadigit{0}}\ {\isacharbrackleft}{\kern0pt}\isactrlbold {\isadigit{0}}{\isacharbrackright}{\kern0pt}\ {\isacharparenleft}{\kern0pt}\isactrlbold {\isadigit{0}}\ \isactrlbold {\isacharequal}{\kern0pt}\ \isactrlbold n{\isadigit{1}}{\isacharparenright}{\kern0pt}{\isasymrbrakk}\ {\isasymLongrightarrow}\ \isavar{{\isasymDelta}}\ {\isasymturnstile}\ \isactrlbold {\isadigit{0}}\ \isactrlbold {\isacharequal}{\kern0pt}\ \isactrlbold n{\isadigit{1}}}%
}%
\SNIP{SIGA-Paper-Statements:thm:sgsi-I1-row-0}{%
\isakeywordONE{thm}\isamarkupfalse%
\ sgsi{\isacharunderscore}{\kern0pt}I{\isadigit{1}}{\isacharunderscore}{\kern0pt}row%
\isanewline%
}%
\SNIP{SIGA-Paper-Statements:thm:sgsi-I1-row-1}{%
\isa{{\isasymlbrakk}{\isasymAnd}\isabound{P}\ \isabound{{\isasymGamma}}\ \isabound{c}{\isachardot}{\kern0pt}\ \isaconst{sgsi{\isacharunderscore}{\kern0pt}ind}\ \isabound{P}\ \isabound{{\isasymGamma}}\ \isabound{c}\ {\isasymLongrightarrow}\ \isafree{X}\ \isabound{P}\ \isabound{{\isasymGamma}}\ \isabound{c}{\isacharsemicolon}{\kern0pt}\ {\isadigit{1}}{\isadigit{0}}\ {\isasymin}\ \isafree{E}{\isacharsemicolon}{\kern0pt}\ \isafree{ar}\ {\isadigit{1}}{\isadigit{0}}\ {\isacharequal}{\kern0pt}\ {\isadigit{1}}{\isacharsemicolon}{\kern0pt}\ {\isasymAnd}\isabound{u}{\isachardot}{\kern0pt}\ \isafree{ante}\ {\isadigit{1}}{\isadigit{0}}\ {\isacharbrackleft}{\kern0pt}\isabound{u}{\isacharbrackright}{\kern0pt}\ {\isacharequal}{\kern0pt}\ \isaconst{sgst{\isacharunderscore}{\kern0pt}ante}\ {\isadigit{1}}{\isadigit{0}}\ {\isacharbrackleft}{\kern0pt}\isabound{u}{\isacharbrackright}{\kern0pt}{\isacharsemicolon}{\kern0pt}\ \isaconst{wfcW}\ {\isacharparenleft}{\kern0pt}\isaconst{wftx}\ \isafree{E}{\isacharparenright}{\kern0pt}\ \isavar{{\isasymDelta}}{\isasymrbrakk}\ {\isasymLongrightarrow}\ \isavar{{\isasymDelta}}\ {\isasymturnstile}\ \isaconst{sri{\isacharunderscore}{\kern0pt}F}\ {\isadigit{1}}{\isadigit{0}}\ {\isacharbrackleft}{\kern0pt}\isactrlbold n{\isadigit{1}}{\isacharbrackright}{\kern0pt}\ {\isacharparenleft}{\kern0pt}\isactrlbold {\isadigit{0}}\ \isactrlbold {\isacharequal}{\kern0pt}\ \isactrlbold n{\isadigit{1}}{\isacharparenright}{\kern0pt}}%
}%
\SNIP{SIGA-Paper-Statements:thm:sgsi-ext-bot-noE-gen-0}{%
\isakeywordONE{thm}\isamarkupfalse%
\ sgsi{\isacharunderscore}{\kern0pt}ext{\isacharunderscore}{\kern0pt}bot{\isacharunderscore}{\kern0pt}noE{\isacharunderscore}{\kern0pt}gen%
\isanewline%
}%
\SNIP{SIGA-Paper-Statements:thm:sgsi-ext-bot-noE-gen-1}{%
\isa{{\isasymlbrakk}{\isasymAnd}\isabound{P}\ \isabound{{\isasymGamma}}\ \isabound{c}{\isachardot}{\kern0pt}\ \isaconst{sgsi{\isacharunderscore}{\kern0pt}ind}\ \isabound{P}\ \isabound{{\isasymGamma}}\ \isabound{c}\ {\isasymLongrightarrow}\ \isafree{X}\ \isabound{P}\ \isabound{{\isasymGamma}}\ \isabound{c}{\isacharsemicolon}{\kern0pt}\ {\isadigit{1}}{\isadigit{0}}\ {\isasymin}\ \isafree{E}{\isacharsemicolon}{\kern0pt}\ \isafree{ar}\ {\isadigit{1}}{\isadigit{0}}\ {\isacharequal}{\kern0pt}\ {\isadigit{1}}{\isacharsemicolon}{\kern0pt}\ {\isasymAnd}\isabound{u}{\isachardot}{\kern0pt}\ \isafree{ante}\ {\isadigit{1}}{\isadigit{0}}\ {\isacharbrackleft}{\kern0pt}\isabound{u}{\isacharbrackright}{\kern0pt}\ {\isacharequal}{\kern0pt}\ \isaconst{sgst{\isacharunderscore}{\kern0pt}ante}\ {\isadigit{1}}{\isadigit{0}}\ {\isacharbrackleft}{\kern0pt}\isabound{u}{\isacharbrackright}{\kern0pt}{\isasymrbrakk}\ {\isasymLongrightarrow}\ {\isasymemptyset}\ {\isasymturnstile}\ \isactrlbold {\isadigit{0}}\ \isactrlbold {\isacharequal}{\kern0pt}\ \isactrlbold n{\isadigit{1}}}%
}%
\SNIP{SIGA-Paper-Statements:thm:sgsi-not-admissible-gen-0}{%
\isakeywordONE{thm}\isamarkupfalse%
\ sgsi{\isacharunderscore}{\kern0pt}not{\isacharunderscore}{\kern0pt}admissible{\isacharunderscore}{\kern0pt}gen%
\isanewline%
}%
\SNIP{SIGA-Paper-Statements:thm:sgsi-not-admissible-gen-1}{%
\isa{{\isasymlbrakk}{\isadigit{1}}{\isadigit{0}}\ {\isasymin}\ \isafree{E}{\isacharsemicolon}{\kern0pt}\ \isafree{ar}\ {\isadigit{1}}{\isadigit{0}}\ {\isacharequal}{\kern0pt}\ {\isadigit{1}}{\isacharsemicolon}{\kern0pt}\ {\isasymAnd}\isabound{u}{\isachardot}{\kern0pt}\ \isafree{ante}\ {\isadigit{1}}{\isadigit{0}}\ {\isacharbrackleft}{\kern0pt}\isabound{u}{\isacharbrackright}{\kern0pt}\ {\isacharequal}{\kern0pt}\ \isaconst{sgst{\isacharunderscore}{\kern0pt}ante}\ {\isadigit{1}}{\isadigit{0}}\ {\isacharbrackleft}{\kern0pt}\isabound{u}{\isacharbrackright}{\kern0pt}{\isacharsemicolon}{\kern0pt}\ {\isasymnot}\ {\isasymemptyset}\ {\isasymturnstile}\ \isactrlbold {\isadigit{0}}\ \isactrlbold {\isacharequal}{\kern0pt}\ \isactrlbold n{\isadigit{1}}{\isasymrbrakk}\ {\isasymLongrightarrow}\ {\isasymemptyset}\ {\isasymturnstile}\ \isaconst{sri{\isacharunderscore}{\kern0pt}F}\ {\isadigit{1}}{\isadigit{0}}\ {\isacharbrackleft}{\kern0pt}\isactrlbold n{\isadigit{1}}{\isacharbrackright}{\kern0pt}\ {\isacharparenleft}{\kern0pt}\isactrlbold {\isadigit{0}}\ \isactrlbold {\isacharequal}{\kern0pt}\ \isactrlbold n{\isadigit{1}}{\isacharparenright}{\kern0pt}\ {\isasymand}\ {\isasymemptyset}\ {\isasymturnstile}\ \isactrlbold n{\isadigit{1}}\ \isactrlbold N\ {\isasymand}\ \isactrlbold v\isactrlsub {\isadigit{0}}\ \isactrlbold N\ {\isasymtriangleright}\ \isactrlbold {\isasymnot}\isaconst{sgsi{\isacharunderscore}{\kern0pt}anteS}\ \isaconst{sgsi{\isacharunderscore}{\kern0pt}S}\ \isactrlbold v\isactrlsub {\isadigit{0}}\ {\isasymtriangleright}\ {\isasymemptyset}\ {\isasymturnstile}\ \isaconst{bsub}\ \isactrlbold v\isactrlsub {\isadigit{0}}\ \isaconst{sgsi{\isacharunderscore}{\kern0pt}S}\ {\isasymand}\ {\isasymemptyset}\ {\isasymturnstile}\ \isactrlbold {\isasymnot}\isaconst{bsub}\ {\isacharparenleft}{\kern0pt}\isactrlbold n{\isadigit{1}}{\isacharparenright}{\kern0pt}\ \isaconst{sgsi{\isacharunderscore}{\kern0pt}S}\ {\isasymand}\ {\isasymnot}\ {\isasymemptyset}\ {\isasymturnstile}\ \isaconst{bsub}\ {\isacharparenleft}{\kern0pt}\isactrlbold n{\isadigit{1}}{\isacharparenright}{\kern0pt}\ \isaconst{sgsi{\isacharunderscore}{\kern0pt}S}}%
}%
\SNIP{SIGA-Paper-Statements:thm:sgsiB-0-0}{%
\isakeywordONE{thm}\isamarkupfalse%
\ sgsiB{\isacharunderscore}{\kern0pt}{\isadigit{0}}%
\isanewline%
}%
\SNIP{SIGA-Paper-Statements:thm:sgsiB-0-1}{%
\isa{\isaconst{sgsiB}\ \isavar{Q}\ {\isadigit{0}}\ {\isacharequal}{\kern0pt}\ \isaconst{False}}%
}%
\SNIP{SIGA-Paper-Statements:thm:sgsiB-Suc-0}{%
\isakeywordONE{thm}\isamarkupfalse%
\ sgsiB{\isacharunderscore}{\kern0pt}Suc%
\isanewline%
}%
\SNIP{SIGA-Paper-Statements:thm:sgsiB-Suc-1}{%
\isa{\isaconst{sgsiB}\ \isavar{Q}\ {\isacharparenleft}{\kern0pt}\isaconst{Suc}\ \isavar{m}{\isacharparenright}{\kern0pt}\ {\isacharequal}{\kern0pt}\ {\isacharparenleft}{\kern0pt}{\isasymnot}\ \isavar{Q}\ \isavar{m}{\isacharparenright}{\kern0pt}}%
}%
\SNIP{SIGA-Paper-Statements:context:sgf-ex+4-0}{%
\isakeywordONE{context}\isamarkupfalse%
\ sgf{\isacharunderscore}{\kern0pt}ex%
}%
\SNIP{SIGA-Paper-Statements:thm:sgf-acc-pos-0}{%
\isakeywordONE{thm}\isamarkupfalse%
\ sgf{\isacharunderscore}{\kern0pt}acc{\isacharunderscore}{\kern0pt}pos%
\isanewline%
}%
\SNIP{SIGA-Paper-Statements:thm:sgf-acc-pos-1}{%
\isa{\isaconst{sgf{\isacharunderscore}{\kern0pt}pos}\ {\isadigit{1}}\ \isaconst{sgf{\isacharunderscore}{\kern0pt}accPhi}}%
}%
\SNIP{SIGA-Paper-Statements:thm:sgf-acc-W-num-0}{%
\isakeywordONE{thm}\isamarkupfalse%
\ sgf{\isacharunderscore}{\kern0pt}acc{\isacharunderscore}{\kern0pt}W{\isacharunderscore}{\kern0pt}num%
\isanewline%
}%
\SNIP{SIGA-Paper-Statements:thm:sgf-acc-W-num-1}{%
\isa{{\isacharparenleft}{\kern0pt}{\isasymAnd}\isabound{x}\ \isabound{y}{\isachardot}{\kern0pt}\ \isafree{ante}\ \isafree{k{\isadigit{0}}}\ {\isacharbrackleft}{\kern0pt}\isabound{x}{\isacharcomma}{\kern0pt}\ \isabound{y}{\isacharbrackright}{\kern0pt}\ {\isacharequal}{\kern0pt}\ \isactrlbold S\ \isabound{y}\ \isactrlbold {\isacharequal}{\kern0pt}\ \isabound{x}{\isacharparenright}{\kern0pt}\ {\isasymLongrightarrow}\ {\isasymemptyset}\ {\isasymturnstile}\ \isaconst{sgf{\isacharunderscore}{\kern0pt}accW}\ \isactrlbold {\isasymcdot}\ {\isacharparenleft}{\kern0pt}\isactrlbold n\isavar{n}{\isacharparenright}{\kern0pt}}%
}%
\SNIP{SIGA-Paper-Statements:thm:sgf-acc-W-any-0}{%
\isakeywordONE{thm}\isamarkupfalse%
\ sgf{\isacharunderscore}{\kern0pt}acc{\isacharunderscore}{\kern0pt}W{\isacharunderscore}{\kern0pt}any%
\isanewline%
}%
\SNIP{SIGA-Paper-Statements:thm:sgf-acc-W-any-1}{%
\isa{{\isasymlbrakk}{\isasymAnd}\isabound{x}\ \isabound{y}{\isachardot}{\kern0pt}\ \isafree{ante}\ \isafree{k{\isadigit{0}}}\ {\isacharbrackleft}{\kern0pt}\isabound{x}{\isacharcomma}{\kern0pt}\ \isabound{y}{\isacharbrackright}{\kern0pt}\ {\isacharequal}{\kern0pt}\ \isactrlbold S\ \isabound{y}\ \isactrlbold {\isacharequal}{\kern0pt}\ \isabound{x}{\isacharsemicolon}{\kern0pt}\ \isavar{{\isasymGamma}}\ {\isasymturnstile}\ \isavar{x}\ \isactrlbold N{\isasymrbrakk}\ {\isasymLongrightarrow}\ \isavar{{\isasymGamma}}\ {\isasymturnstile}\ \isaconst{sgf{\isacharunderscore}{\kern0pt}accW}\ \isactrlbold {\isasymcdot}\ \isavar{x}}%
}%
\SNIP{SIGA-Paper-Statements:thm:sgr-pW-iff-acc-0}{%
\isakeywordONE{thm}\isamarkupfalse%
\ sgr{\isacharunderscore}{\kern0pt}pW{\isacharunderscore}{\kern0pt}iff{\isacharunderscore}{\kern0pt}acc%
\isanewline%
}%
\SNIP{SIGA-Paper-Statements:thm:sgr-pW-iff-acc-1}{%
\isa{{\isasymlbrakk}{\isasymAnd}\isabound{x}\ \isabound{y}{\isachardot}{\kern0pt}\ \isafree{ante}\ \isafree{k{\isadigit{0}}}\ {\isacharbrackleft}{\kern0pt}\isabound{x}{\isacharcomma}{\kern0pt}\ \isabound{y}{\isacharbrackright}{\kern0pt}\ {\isacharequal}{\kern0pt}\ \isactrlbold S\ \isabound{y}\ \isactrlbold {\isacharequal}{\kern0pt}\ \isabound{x}{\isacharsemicolon}{\kern0pt}\ \isaconst{wfcW}\ {\isacharparenleft}{\kern0pt}\isaconst{wftx}\ \isafree{E}{\isacharparenright}{\kern0pt}\ \isavar{{\isasymGamma}}{\isacharsemicolon}{\kern0pt}\ \isavar{{\isasymGamma}}\ {\isasymturnstile}\ \isavar{x}\ \isactrlbold N{\isasymrbrakk}\ {\isasymLongrightarrow}\ {\isacharparenleft}{\kern0pt}\isavar{{\isasymGamma}}\ {\isasymturnstile}\ \isaconst{sgf{\isacharunderscore}{\kern0pt}accW}\ \isactrlbold {\isasymcdot}\ \isavar{x}{\isacharparenright}{\kern0pt}\ {\isacharequal}{\kern0pt}\ {\isacharparenleft}{\kern0pt}\isavar{{\isasymGamma}}\ {\isasymturnstile}\ \isaconst{trmAcc}\ \isaconst{sgr{\isacharunderscore}{\kern0pt}predR}\ \isactrlbold {\isasymcdot}\ \isavar{x}{\isacharparenright}{\kern0pt}}%
}%
\SNIP{SIGA-Paper-Statements:thm:sgr-pacc-all-0}{%
\isakeywordONE{thm}\isamarkupfalse%
\ sgr{\isacharunderscore}{\kern0pt}pacc{\isacharunderscore}{\kern0pt}all%
\isanewline%
}%
\SNIP{SIGA-Paper-Statements:thm:sgr-pacc-all-1}{%
\isa{{\isacharparenleft}{\kern0pt}{\isasymAnd}\isabound{x}\ \isabound{y}{\isachardot}{\kern0pt}\ \isafree{ante}\ \isafree{k{\isadigit{0}}}\ {\isacharbrackleft}{\kern0pt}\isabound{x}{\isacharcomma}{\kern0pt}\ \isabound{y}{\isacharbrackright}{\kern0pt}\ {\isacharequal}{\kern0pt}\ \isactrlbold S\ \isabound{y}\ \isactrlbold {\isacharequal}{\kern0pt}\ \isabound{x}{\isacharparenright}{\kern0pt}\ {\isasymLongrightarrow}\ {\isasymemptyset}\ {\isasymturnstile}\ \isactrlbold A\ \isactrlbold {\isasymcdot}\ {\isacharparenleft}{\kern0pt}\isactrlbold {\isasymlambda}\isaconst{trmAcc}\ \isaconst{sgr{\isacharunderscore}{\kern0pt}predR}\ \isactrlbold {\isasymcdot}\ \isactrlbold v\isactrlsub {\isadigit{0}}{\isacharparenright}{\kern0pt}}%
}%
\SNIP{SIGA-Paper-Statements:context:sgf-hostG+3-0}{%
\isakeywordONE{context}\isamarkupfalse%
\ sgf{\isacharunderscore}{\kern0pt}hostG%
}%
\SNIP{SIGA-Paper-Statements:thm:sgv-acc-intro-0}{%
\isakeywordONE{thm}\isamarkupfalse%
\ sgv{\isacharunderscore}{\kern0pt}acc{\isacharunderscore}{\kern0pt}intro%
\isanewline%
}%
\SNIP{SIGA-Paper-Statements:thm:sgv-acc-intro-1}{%
\isa{{\isasymlbrakk}\isaconst{wfcW}\ {\isacharparenleft}{\kern0pt}\isaconst{wftx}\ \isafree{E}{\isacharparenright}{\kern0pt}\ \isavar{{\isasymGamma}}{\isacharsemicolon}{\kern0pt}\ \isaconst{Syntax{\isacharunderscore}{\kern0pt}Term{\isachardot}{\kern0pt}closed}\ \isavar{R}{\isacharsemicolon}{\kern0pt}\ \isaconst{wft}\ \isavar{R}{\isacharsemicolon}{\kern0pt}\ \isaconst{wft}\ \isavar{x}{\isacharsemicolon}{\kern0pt}\ {\isasymAnd}\isabound{{\isasymDelta}}\ \isabound{j}{\isachardot}{\kern0pt}\ {\isasymlbrakk}\isaconst{wfcW}\ {\isacharparenleft}{\kern0pt}\isaconst{wftx}\ \isafree{E}{\isacharparenright}{\kern0pt}\ \isabound{{\isasymDelta}}{\isacharsemicolon}{\kern0pt}\ \isaconst{sgv{\isacharunderscore}{\kern0pt}ext}\ \isavar{{\isasymGamma}}\ \isabound{{\isasymDelta}}{\isacharsemicolon}{\kern0pt}\ \isabound{{\isasymDelta}}\ {\isasymVdash}\ \isabound{j}\ \isactrlbold N{\isasymrbrakk}\ {\isasymLongrightarrow}\ \isabound{{\isasymDelta}}\ {\isasymVdash}\ \isactrlbold {\isasymnot}\isavar{R}\ \isactrlbold {\isasymcdot}\ \isabound{j}\ \isactrlbold {\isasymcdot}\ \isavar{x}\ \isactrlbold {\isasymor}\ \isaconst{trmAcc}\ \isavar{R}\ \isactrlbold {\isasymcdot}\ \isabound{j}{\isasymrbrakk}\ {\isasymLongrightarrow}\ \isavar{{\isasymGamma}}\ {\isasymVdash}\ \isaconst{trmAcc}\ \isavar{R}\ \isactrlbold {\isasymcdot}\ \isavar{x}}%
}%
\SNIP{SIGA-Paper-Statements:thm:sgv-TI-0}{%
\isakeywordONE{thm}\isamarkupfalse%
\ sgv{\isacharunderscore}{\kern0pt}TI%
\isanewline%
}%
\SNIP{SIGA-Paper-Statements:thm:sgv-TI-1}{%
\isa{{\isasymlbrakk}\isaconst{wfcW}\ {\isacharparenleft}{\kern0pt}\isaconst{wftx}\ \isafree{E}{\isacharparenright}{\kern0pt}\ \isavar{{\isasymGamma}}{\isacharsemicolon}{\kern0pt}\ \isaconst{Syntax{\isacharunderscore}{\kern0pt}Term{\isachardot}{\kern0pt}closed}\ \isavar{R}{\isacharsemicolon}{\kern0pt}\ \isaconst{wft}\ \isavar{R}{\isacharsemicolon}{\kern0pt}\ \isaconst{wftx}\ \isafree{E}\ \isavar{c}{\isacharsemicolon}{\kern0pt}\ \isavar{{\isasymGamma}}\ {\isasymturnstile}\ \isaconst{trmAcc}\ \isavar{R}\ \isactrlbold {\isasymcdot}\ \isavar{x}{\isacharsemicolon}{\kern0pt}\ \isavar{{\isasymGamma}}\ {\isasymturnstile}\ \isavar{x}\ \isactrlbold N{\isacharsemicolon}{\kern0pt}\ {\isasymAnd}\isabound{{\isasymDelta}}\ \isabound{z}{\isachardot}{\kern0pt}\ {\isasymlbrakk}\isaconst{wfcW}\ {\isacharparenleft}{\kern0pt}\isaconst{wftx}\ \isafree{E}{\isacharparenright}{\kern0pt}\ \isabound{{\isasymDelta}}{\isacharsemicolon}{\kern0pt}\ {\isasymAnd}\isabound{{\isasymphi}}{\isachardot}{\kern0pt}\ \isavar{{\isasymGamma}}\ {\isasymturnstile}\ \isabound{{\isasymphi}}\ {\isasymLongrightarrow}\ \isabound{{\isasymDelta}}\ {\isasymturnstile}\ \isabound{{\isasymphi}}{\isacharsemicolon}{\kern0pt}\ \isaconst{wft}\ \isabound{z}{\isacharsemicolon}{\kern0pt}\ \isabound{{\isasymDelta}}\ {\isasymturnstile}\ \isabound{z}\ \isactrlbold N{\isacharsemicolon}{\kern0pt}\ \isabound{{\isasymDelta}}\ {\isasymturnstile}\ \isactrlbold A\ \isactrlbold {\isasymcdot}\ {\isacharparenleft}{\kern0pt}\isactrlbold {\isasymlambda}{\isacharparenleft}{\kern0pt}\isactrlbold {\isasymnot}\isavar{R}\ \isactrlbold {\isasymcdot}\ \isactrlbold v\isactrlsub {\isadigit{0}}\ \isactrlbold {\isasymcdot}\ {\isacharparenleft}{\kern0pt}{\isasymupharpoonleft}\isabound{z}{\isacharparenright}{\kern0pt}\ \isactrlbold {\isasymor}\ \isavar{c}{\isacharparenright}{\kern0pt}{\isacharparenright}{\kern0pt}{\isasymrbrakk}\ {\isasymLongrightarrow}\ \isabound{{\isasymDelta}}\ {\isasymturnstile}\ \isaconst{bsub}\ \isabound{z}\ \isavar{c}{\isasymrbrakk}\ {\isasymLongrightarrow}\ \isavar{{\isasymGamma}}\ {\isasymturnstile}\ \isaconst{bsub}\ \isavar{x}\ \isavar{c}}%
}%
\SNIP{SIGA-Paper-Statements:thm:sgv-g-IH-0}{%
\isakeywordONE{thm}\isamarkupfalse%
\ sgv{\isacharunderscore}{\kern0pt}g{\isacharunderscore}{\kern0pt}IH%
\isanewline%
}%
\SNIP{SIGA-Paper-Statements:thm:sgv-g-IH-1}{%
\isa{{\isasymlbrakk}\isavar{{\isasymGamma}}\ {\isasymturnstile}\ \isactrlbold A\ \isactrlbold {\isasymcdot}\ {\isacharparenleft}{\kern0pt}\isactrlbold {\isasymlambda}{\isacharparenleft}{\kern0pt}\isactrlbold {\isasymnot}\isavar{R}\ \isactrlbold {\isasymcdot}\ \isactrlbold v\isactrlsub {\isadigit{0}}\ \isactrlbold {\isasymcdot}\ {\isacharparenleft}{\kern0pt}{\isasymupharpoonleft}\isavar{z}{\isacharparenright}{\kern0pt}\ \isactrlbold {\isasymor}\ \isavar{c}{\isacharparenright}{\kern0pt}{\isacharparenright}{\kern0pt}{\isacharsemicolon}{\kern0pt}\ \isaconst{Syntax{\isacharunderscore}{\kern0pt}Term{\isachardot}{\kern0pt}closed}\ \isavar{R}{\isacharsemicolon}{\kern0pt}\ \isavar{{\isasymGamma}}\ {\isasymturnstile}\ \isavar{R}\ \isactrlbold {\isasymcdot}\ \isavar{y}\ \isactrlbold {\isasymcdot}\ \isavar{z}{\isacharsemicolon}{\kern0pt}\ \isavar{{\isasymGamma}}\ {\isasymturnstile}\ \isavar{y}\ \isactrlbold N{\isasymrbrakk}\ {\isasymLongrightarrow}\ \isavar{{\isasymGamma}}\ {\isasymturnstile}\ \isaconst{bsub}\ \isavar{y}\ \isavar{c}}%
}%
\SNIP{SIGA-Paper-Statements:context:rga+46-0}{%
\isakeywordONE{context}\isamarkupfalse%
\ rga%
}%
\SNIP{SIGA-Paper-Statements:thm:sgfpred-consistent-0}{%
\isakeywordONE{thm}\isamarkupfalse%
\ sgfpred{\isacharunderscore}{\kern0pt}consistent%
\isanewline%
}%
\SNIP{SIGA-Paper-Statements:thm:sgfpred-consistent-1}{%
\isa{{\isasymnot}\ \isaconst{prf{\isacharunderscore}{\kern0pt}derives{\isachardot}{\kern0pt}entails}\ {\isacharparenleft}{\kern0pt}\isaconst{sri{\isacharunderscore}{\kern0pt}host{\isachardot}{\kern0pt}sri{\isacharunderscore}{\kern0pt}derives}\ {\isacharbraceleft}{\kern0pt}{\isadigit{1}}{\isadigit{0}}{\isacharbraceright}{\kern0pt}\ {\isacharparenleft}{\kern0pt}{\isasymlambda}{\isacharunderscore}{\kern0pt}{\isachardot}{\kern0pt}\ {\isadigit{2}}{\isacharparenright}{\kern0pt}\ \isaconst{sgf{\isacharunderscore}{\kern0pt}pred{\isacharunderscore}{\kern0pt}ante}\ {\isacharparenleft}{\kern0pt}\isaconst{sri{\isacharunderscore}{\kern0pt}tab{\isachardot}{\kern0pt}sgf{\isacharunderscore}{\kern0pt}gfix}\ {\isacharbraceleft}{\kern0pt}{\isadigit{1}}{\isadigit{0}}{\isacharbraceright}{\kern0pt}\ {\isacharparenleft}{\kern0pt}{\isasymlambda}{\isacharunderscore}{\kern0pt}{\isachardot}{\kern0pt}\ {\isadigit{2}}{\isacharparenright}{\kern0pt}{\isacharparenright}{\kern0pt}\ {\isacharparenleft}{\kern0pt}{\isasymlambda}{\isacharunderscore}{\kern0pt}\ {\isacharunderscore}{\kern0pt}{\isachardot}{\kern0pt}\ {\isacharbrackleft}{\kern0pt}{\isacharbrackright}{\kern0pt}{\isacharparenright}{\kern0pt}{\isacharparenright}{\kern0pt}\ {\isasymemptyset}\ {\isacharparenleft}{\kern0pt}\isactrlbold {\isadigit{0}}\ \isactrlbold {\isacharequal}{\kern0pt}\ \isactrlbold n{\isadigit{1}}{\isacharparenright}{\kern0pt}}%
}%
\SNIP{SIGA-Paper-Statements:thm:sgfpred-W-true-0}{%
\isakeywordONE{thm}\isamarkupfalse%
\ sgfpred{\isacharunderscore}{\kern0pt}W{\isacharunderscore}{\kern0pt}true%
\isanewline%
}%
\SNIP{SIGA-Paper-Statements:thm:sgfpred-W-true-1}{%
\isa{{\isasymexists}\isabound{s}{\isachardot}{\kern0pt}\ \isaconst{sri{\isacharunderscore}{\kern0pt}host{\isachardot}{\kern0pt}rko}\ {\isacharbraceleft}{\kern0pt}{\isadigit{1}}{\isadigit{0}}{\isacharbraceright}{\kern0pt}\ {\isacharparenleft}{\kern0pt}{\isasymlambda}{\isacharunderscore}{\kern0pt}{\isachardot}{\kern0pt}\ {\isadigit{2}}{\isacharparenright}{\kern0pt}\ {\isacharparenleft}{\kern0pt}{\isasymlambda}{\isacharunderscore}{\kern0pt}{\isachardot}{\kern0pt}\ {\isadigit{0}}{\isacharparenright}{\kern0pt}\ \isaconst{sgf{\isacharunderscore}{\kern0pt}pred{\isacharunderscore}{\kern0pt}ante}\ {\isacharparenleft}{\kern0pt}\isaconst{sri{\isacharunderscore}{\kern0pt}tab{\isachardot}{\kern0pt}sgf{\isacharunderscore}{\kern0pt}gfix}\ {\isacharbraceleft}{\kern0pt}{\isadigit{1}}{\isadigit{0}}{\isacharbraceright}{\kern0pt}\ {\isacharparenleft}{\kern0pt}{\isasymlambda}{\isacharunderscore}{\kern0pt}{\isachardot}{\kern0pt}\ {\isadigit{2}}{\isacharparenright}{\kern0pt}{\isacharparenright}{\kern0pt}\ {\isacharparenleft}{\kern0pt}{\isasymlambda}{\isacharunderscore}{\kern0pt}\ {\isacharunderscore}{\kern0pt}{\isachardot}{\kern0pt}\ {\isacharbrackleft}{\kern0pt}{\isacharbrackright}{\kern0pt}{\isacharparenright}{\kern0pt}\ {\isacharparenleft}{\kern0pt}\isaconst{sri{\isacharunderscore}{\kern0pt}host{\isachardot}{\kern0pt}sri{\isacharunderscore}{\kern0pt}L}\ \isaconst{sri{\isacharunderscore}{\kern0pt}nlt}\ {\isacharbraceleft}{\kern0pt}{\isadigit{1}}{\isadigit{0}}{\isacharbraceright}{\kern0pt}\ {\isacharparenleft}{\kern0pt}{\isasymlambda}{\isacharunderscore}{\kern0pt}{\isachardot}{\kern0pt}\ {\isadigit{2}}{\isacharparenright}{\kern0pt}\ {\isacharparenleft}{\kern0pt}{\isasymlambda}{\isacharunderscore}{\kern0pt}{\isachardot}{\kern0pt}\ {\isadigit{0}}{\isacharparenright}{\kern0pt}\ \isaconst{sgf{\isacharunderscore}{\kern0pt}pred{\isacharunderscore}{\kern0pt}ante}\ {\isacharparenleft}{\kern0pt}\isaconst{sri{\isacharunderscore}{\kern0pt}tab{\isachardot}{\kern0pt}sgf{\isacharunderscore}{\kern0pt}gfix}\ {\isacharbraceleft}{\kern0pt}{\isadigit{1}}{\isadigit{0}}{\isacharbraceright}{\kern0pt}\ {\isacharparenleft}{\kern0pt}{\isasymlambda}{\isacharunderscore}{\kern0pt}{\isachardot}{\kern0pt}\ {\isadigit{2}}{\isacharparenright}{\kern0pt}{\isacharparenright}{\kern0pt}\ {\isacharparenleft}{\kern0pt}{\isasymlambda}{\isacharunderscore}{\kern0pt}\ {\isacharunderscore}{\kern0pt}{\isachardot}{\kern0pt}\ {\isacharbrackleft}{\kern0pt}{\isacharbrackright}{\kern0pt}{\isacharparenright}{\kern0pt}{\isacharparenright}{\kern0pt}\ {\isacharparenleft}{\kern0pt}{\isasymlambda}{\isacharunderscore}{\kern0pt}{\isachardot}{\kern0pt}\ \isaconst{True}{\isacharparenright}{\kern0pt}\ \isabound{s}\ {\isacharparenleft}{\kern0pt}\isaconst{sgf{\isacharunderscore}{\kern0pt}Gfix}\ {\isacharparenleft}{\kern0pt}\isaconst{sgf{\isacharunderscore}{\kern0pt}ex{\isachardot}{\kern0pt}sgf{\isacharunderscore}{\kern0pt}accPhi}\ {\isadigit{1}}{\isadigit{0}}{\isacharparenright}{\kern0pt}\ \isactrlbold {\isasymcdot}\ {\isacharparenleft}{\kern0pt}\isactrlbold n\isavar{n}{\isacharparenright}{\kern0pt}{\isacharparenright}{\kern0pt}\ {\isasymlbrace}\isaconst{True}{\isasymrbrace}}%
}%
\SNIP{SIGA-Paper-Statements:context:sgf-hostG+4-0}{%
\isakeywordONE{context}\isamarkupfalse%
\ sgf{\isacharunderscore}{\kern0pt}hostG%
}%
\SNIP{SIGA-Paper-Statements:thm:sgv-LgenR-0}{%
\isakeywordONE{thm}\isamarkupfalse%
\ sgv{\isacharunderscore}{\kern0pt}LgenR%
\isanewline%
}%
\SNIP{SIGA-Paper-Statements:thm:sgv-LgenR-1}{%
\isa{{\isasymlbrakk}\isaconst{wfcW}\ {\isacharparenleft}{\kern0pt}\isaconst{wftx}\ \isafree{E}{\isacharparenright}{\kern0pt}\ \isavar{{\isasymGamma}}{\isacharsemicolon}{\kern0pt}\ \isavar{{\isasymGamma}}\ {\isasymVdash}\ \isavar{c}\ \isactrlbold N{\isacharsemicolon}{\kern0pt}\ \isavar{{\isasymGamma}}\ {\isasymVdash}\ \isavar{d}\ \isactrlbold N{\isacharsemicolon}{\kern0pt}\ \isavar{{\isasymGamma}}\ {\isasymVdash}\ \isaconst{vAcc}\ \isactrlbold {\isasymcdot}\ \isavar{d}{\isacharsemicolon}{\kern0pt}\ {\isasymAnd}\isabound{{\isasymDelta}}\ \isabound{c{\isacharprime}{\kern0pt}}\ \isabound{e{\isacharprime}{\kern0pt}}{\isachardot}{\kern0pt}\ {\isasymlbrakk}\isaconst{wfcW}\ {\isacharparenleft}{\kern0pt}\isaconst{wftx}\ \isafree{E}{\isacharparenright}{\kern0pt}\ \isabound{{\isasymDelta}}{\isacharsemicolon}{\kern0pt}\ \isaconst{sgv{\isacharunderscore}{\kern0pt}ext}\ \isavar{{\isasymGamma}}\ \isabound{{\isasymDelta}}{\isacharsemicolon}{\kern0pt}\ \isabound{{\isasymDelta}}\ {\isasymVdash}\ \isabound{c{\isacharprime}{\kern0pt}}\ \isactrlbold N{\isacharsemicolon}{\kern0pt}\ \isabound{{\isasymDelta}}\ {\isasymVdash}\ \isaconst{vOp}\ \isactrlbold {\isasymcdot}\ \isabound{c{\isacharprime}{\kern0pt}}\ \isactrlbold {\isasymcdot}\ \isavar{c}{\isacharsemicolon}{\kern0pt}\ \isabound{{\isasymDelta}}\ {\isasymVdash}\ \isabound{e{\isacharprime}{\kern0pt}}\ \isactrlbold N{\isacharsemicolon}{\kern0pt}\ \isabound{{\isasymDelta}}\ {\isasymVdash}\ \isaconst{vAcc}\ \isactrlbold {\isasymcdot}\ \isabound{e{\isacharprime}{\kern0pt}}{\isasymrbrakk}\ {\isasymLongrightarrow}\ \isabound{{\isasymDelta}}\ {\isasymVdash}\ \isaconst{RC}\ \isabound{c{\isacharprime}{\kern0pt}}\ \isabound{e{\isacharprime}{\kern0pt}}{\isasymrbrakk}\ {\isasymLongrightarrow}\ \isavar{{\isasymGamma}}\ {\isasymVdash}\ \isaconst{RC}\ \isavar{c}\ \isavar{d}}%
}%
\SNIP{SIGA-Paper-Statements:thm:sgv-TI-R-0}{%
\isakeywordONE{thm}\isamarkupfalse%
\ sgv{\isacharunderscore}{\kern0pt}TI{\isacharunderscore}{\kern0pt}R%
\isanewline%
}%
\SNIP{SIGA-Paper-Statements:thm:sgv-TI-R-1}{%
\isa{{\isasymlbrakk}\isaconst{wfcW}\ {\isacharparenleft}{\kern0pt}\isaconst{wftx}\ \isafree{E}{\isacharparenright}{\kern0pt}\ \isavar{{\isasymGamma}}{\isacharsemicolon}{\kern0pt}\ \isaconst{Syntax{\isacharunderscore}{\kern0pt}Term{\isachardot}{\kern0pt}closed}\ \isavar{R}{\isacharsemicolon}{\kern0pt}\ \isaconst{wft}\ \isavar{R}{\isacharsemicolon}{\kern0pt}\ \isaconst{wft}\ \isavar{c}{\isacharsemicolon}{\kern0pt}\ \isavar{{\isasymGamma}}\ {\isasymVdash}\ \isaconst{trmAcc}\ \isavar{R}\ \isactrlbold {\isasymcdot}\ \isavar{x}{\isacharsemicolon}{\kern0pt}\ \isavar{{\isasymGamma}}\ {\isasymVdash}\ \isavar{x}\ \isactrlbold N{\isacharsemicolon}{\kern0pt}\ {\isasymAnd}\isabound{{\isasymDelta}}\ \isabound{z}{\isachardot}{\kern0pt}\ {\isasymlbrakk}\isaconst{wfcW}\ {\isacharparenleft}{\kern0pt}\isaconst{wftx}\ \isafree{E}{\isacharparenright}{\kern0pt}\ \isabound{{\isasymDelta}}{\isacharsemicolon}{\kern0pt}\ \isaconst{sgv{\isacharunderscore}{\kern0pt}ext}\ \isavar{{\isasymGamma}}\ \isabound{{\isasymDelta}}{\isacharsemicolon}{\kern0pt}\ \isabound{{\isasymDelta}}\ {\isasymVdash}\ \isabound{z}\ \isactrlbold N{\isacharsemicolon}{\kern0pt}\ \isabound{{\isasymDelta}}\ {\isasymVdash}\ \isactrlbold A\ \isactrlbold {\isasymcdot}\ {\isacharparenleft}{\kern0pt}\isactrlbold {\isasymlambda}{\isacharparenleft}{\kern0pt}\isactrlbold {\isasymnot}\isavar{R}\ \isactrlbold {\isasymcdot}\ \isactrlbold v\isactrlsub {\isadigit{0}}\ \isactrlbold {\isasymcdot}\ {\isacharparenleft}{\kern0pt}{\isasymupharpoonleft}\isabound{z}{\isacharparenright}{\kern0pt}\ \isactrlbold {\isasymor}\ \isavar{c}{\isacharparenright}{\kern0pt}{\isacharparenright}{\kern0pt}{\isasymrbrakk}\ {\isasymLongrightarrow}\ \isabound{{\isasymDelta}}\ {\isasymVdash}\ \isaconst{bsub}\ \isabound{z}\ \isavar{c}{\isasymrbrakk}\ {\isasymLongrightarrow}\ \isavar{{\isasymGamma}}\ {\isasymVdash}\ \isaconst{bsub}\ \isavar{x}\ \isavar{c}}%
}%
\SNIP{SIGA-Paper-Statements:context:gcalc-gfix+1-0}{%
\isakeywordONE{context}\isamarkupfalse%
\ gcalc{\isacharunderscore}{\kern0pt}gfix%
}%
\SNIP{SIGA-Paper-Statements:thm:sgv-WF-gamma0-of-RCacc-0}{%
\isakeywordONE{thm}\isamarkupfalse%
\ sgv{\isacharunderscore}{\kern0pt}WF{\isacharunderscore}{\kern0pt}gamma{\isadigit{0}}{\isacharunderscore}{\kern0pt}of{\isacharunderscore}{\kern0pt}RCacc%
\isanewline%
}%
\SNIP{SIGA-Paper-Statements:thm:sgv-WF-gamma0-of-RCacc-1}{%
\isa{{\isacharparenleft}{\kern0pt}{\isasymAnd}\isabound{{\isasymGamma}}\ \isabound{c}\ \isabound{d}{\isachardot}{\kern0pt}\ {\isasymlbrakk}\isaconst{wfc}\ \isabound{{\isasymGamma}}{\isacharsemicolon}{\kern0pt}\ \isabound{{\isasymGamma}}\ {\isasymturnstile}\ \isabound{c}\ \isactrlbold N{\isacharsemicolon}{\kern0pt}\ \isabound{{\isasymGamma}}\ {\isasymturnstile}\ \isabound{d}\ \isactrlbold N{\isacharsemicolon}{\kern0pt}\ \isabound{{\isasymGamma}}\ {\isasymturnstile}\ \isaconst{rga{\isachardot}{\kern0pt}vAcc}\ \isactrlbold {\isasymcdot}\ \isabound{c}{\isacharsemicolon}{\kern0pt}\ \isabound{{\isasymGamma}}\ {\isasymturnstile}\ \isaconst{rga{\isachardot}{\kern0pt}vAcc}\ \isactrlbold {\isasymcdot}\ \isabound{d}{\isasymrbrakk}\ {\isasymLongrightarrow}\ \isabound{{\isasymGamma}}\ {\isasymturnstile}\ \isaconst{rga{\isachardot}{\kern0pt}RC}\ \isabound{c}\ \isabound{d}{\isacharparenright}{\kern0pt}\ {\isasymLongrightarrow}\ {\isasymemptyset}\ {\isasymturnstile}\ \isaconst{rga{\isachardot}{\kern0pt}trmWF}\ \isaconst{rga{\isachardot}{\kern0pt}trmNatD}\ \isaconst{rga{\isachardot}{\kern0pt}vOp}}%
}%
\SNIP{SIGA-Paper-Statements:thm:sgv-RCacc-of-accbiv-0}{%
\isakeywordONE{thm}\isamarkupfalse%
\ sgv{\isacharunderscore}{\kern0pt}RCacc{\isacharunderscore}{\kern0pt}of{\isacharunderscore}{\kern0pt}accbiv%
\isanewline%
}%
\SNIP{SIGA-Paper-Statements:thm:sgv-RCacc-of-accbiv-1}{%
\isa{{\isasymlbrakk}\isaconst{gcalc{\isacharunderscore}{\kern0pt}accbiv}\ {\isacharparenleft}{\kern0pt}{\isasymturnstile}{\isacharparenright}{\kern0pt}\ \isaconst{rga{\isachardot}{\kern0pt}vOp}{\isacharsemicolon}{\kern0pt}\ \isaconst{wfc}\ \isavar{{\isasymGamma}}{\isacharsemicolon}{\kern0pt}\ \isavar{{\isasymGamma}}\ {\isasymturnstile}\ \isavar{c}\ \isactrlbold N{\isacharsemicolon}{\kern0pt}\ \isavar{{\isasymGamma}}\ {\isasymturnstile}\ \isavar{d}\ \isactrlbold N{\isacharsemicolon}{\kern0pt}\ \isavar{{\isasymGamma}}\ {\isasymturnstile}\ \isaconst{rga{\isachardot}{\kern0pt}vAcc}\ \isactrlbold {\isasymcdot}\ \isavar{c}{\isacharsemicolon}{\kern0pt}\ \isavar{{\isasymGamma}}\ {\isasymturnstile}\ \isaconst{rga{\isachardot}{\kern0pt}vAcc}\ \isactrlbold {\isasymcdot}\ \isavar{d}{\isasymrbrakk}\ {\isasymLongrightarrow}\ \isavar{{\isasymGamma}}\ {\isasymturnstile}\ \isaconst{rga{\isachardot}{\kern0pt}RC}\ \isavar{c}\ \isavar{d}}%
}%
\SNIP{SIGA-Paper-Statements:thm:g-WF-gamma0-of-accbiv-0}{%
\isakeywordONE{thm}\isamarkupfalse%
\ g{\isacharunderscore}{\kern0pt}WF{\isacharunderscore}{\kern0pt}gamma{\isadigit{0}}{\isacharunderscore}{\kern0pt}of{\isacharunderscore}{\kern0pt}accbiv%
\isanewline%
}%
\SNIP{SIGA-Paper-Statements:thm:g-WF-gamma0-of-accbiv-1}{%
\isa{\isaconst{gcalc{\isacharunderscore}{\kern0pt}accbiv}\ {\isacharparenleft}{\kern0pt}{\isasymturnstile}{\isacharparenright}{\kern0pt}\ \isaconst{rga{\isachardot}{\kern0pt}vOp}\ {\isasymLongrightarrow}\ {\isasymemptyset}\ {\isasymturnstile}\ \isaconst{rga{\isachardot}{\kern0pt}trmWF}\ \isaconst{rga{\isachardot}{\kern0pt}trmNatD}\ \isaconst{rga{\isachardot}{\kern0pt}vOp}}%
}%
\SNIP{SIGA-Paper-Statements:thm:g-accbiv-of-WF-gamma0-0}{%
\isakeywordONE{thm}\isamarkupfalse%
\ g{\isacharunderscore}{\kern0pt}accbiv{\isacharunderscore}{\kern0pt}of{\isacharunderscore}{\kern0pt}WF{\isacharunderscore}{\kern0pt}gamma{\isadigit{0}}%
\isanewline%
}%
\SNIP{SIGA-Paper-Statements:thm:g-accbiv-of-WF-gamma0-1}{%
\isa{{\isasymemptyset}\ {\isasymturnstile}\ \isaconst{rga{\isachardot}{\kern0pt}trmWF}\ \isaconst{rga{\isachardot}{\kern0pt}trmNatD}\ \isaconst{rga{\isachardot}{\kern0pt}vOp}\ {\isasymLongrightarrow}\ \isaconst{gcalc{\isacharunderscore}{\kern0pt}accbiv}\ {\isacharparenleft}{\kern0pt}{\isasymturnstile}{\isacharparenright}{\kern0pt}\ \isaconst{rga{\isachardot}{\kern0pt}vOp}}%
}%
\SNIP{SIGA-Paper-Statements:thm:vk-RCall-main-0}{%
\isakeywordONE{thm}\isamarkupfalse%
\ vk{\isacharunderscore}{\kern0pt}RCall{\isacharunderscore}{\kern0pt}main%
\isanewline%
}%
\SNIP{SIGA-Paper-Statements:thm:vk-RCall-main-1}{%
\isa{{\isasymlbrakk}\isaconst{gcalc{\isacharunderscore}{\kern0pt}accbiv}\ {\isacharparenleft}{\kern0pt}{\isasymturnstile}{\isacharparenright}{\kern0pt}\ \isaconst{rga{\isachardot}{\kern0pt}vOp}{\isacharsemicolon}{\kern0pt}\ \isaconst{wfc}\ \isavar{{\isasymGamma}}{\isacharsemicolon}{\kern0pt}\ \isavar{{\isasymGamma}}\ {\isasymturnstile}\ \isavar{c}\ \isactrlbold N{\isacharsemicolon}{\kern0pt}\ \isavar{{\isasymGamma}}\ {\isasymturnstile}\ \isaconst{rga{\isachardot}{\kern0pt}vAcc}\ \isactrlbold {\isasymcdot}\ \isavar{c}{\isasymrbrakk}\ {\isasymLongrightarrow}\ \isavar{{\isasymGamma}}\ {\isasymturnstile}\ \isaconst{rga{\isachardot}{\kern0pt}RCall}\ \isavar{c}}%
}%
\SNIP{SIGA-Paper-Statements:context:gi+8-0}{%
\isakeywordONE{context}\isamarkupfalse%
\ gi%
}%
\SNIP{SIGA-Paper-Statements:thm:sgv-gi-not-RCacc-0}{%
\isakeywordONE{thm}\isamarkupfalse%
\ sgv{\isacharunderscore}{\kern0pt}gi{\isacharunderscore}{\kern0pt}not{\isacharunderscore}{\kern0pt}RCacc%
\isanewline%
}%
\SNIP{SIGA-Paper-Statements:thm:sgv-gi-not-RCacc-1}{%
\isa{{\isasymnot}\ {\isacharparenleft}{\kern0pt}{\isasymforall}\isabound{{\isasymGamma}}\ \isabound{c}\ \isabound{d}{\isachardot}{\kern0pt}\ \isaconst{wfc}\ \isabound{{\isasymGamma}}\ {\isasymlongrightarrow}\ \isabound{{\isasymGamma}}\ {\isasymturnstile}\ \isabound{c}\ \isactrlbold N\ {\isasymlongrightarrow}\ \isabound{{\isasymGamma}}\ {\isasymturnstile}\ \isabound{d}\ \isactrlbold N\ {\isasymlongrightarrow}\ \isabound{{\isasymGamma}}\ {\isasymturnstile}\ \isaconst{rga{\isachardot}{\kern0pt}vAcc}\ \isactrlbold {\isasymcdot}\ \isabound{c}\ {\isasymlongrightarrow}\ \isabound{{\isasymGamma}}\ {\isasymturnstile}\ \isaconst{rga{\isachardot}{\kern0pt}vAcc}\ \isactrlbold {\isasymcdot}\ \isabound{d}\ {\isasymlongrightarrow}\ \isabound{{\isasymGamma}}\ {\isasymturnstile}\ \isaconst{rga{\isachardot}{\kern0pt}RC}\ \isabound{c}\ \isabound{d}{\isacharparenright}{\kern0pt}}%
}%
\SNIP{SIGA-Paper-Statements:thm:gi-WF-gamma0-of-bivalence-0}{%
\isakeywordONE{thm}\isamarkupfalse%
\ gi{\isacharunderscore}{\kern0pt}WF{\isacharunderscore}{\kern0pt}gamma{\isadigit{0}}{\isacharunderscore}{\kern0pt}of{\isacharunderscore}{\kern0pt}bivalence%
\isanewline%
}%
\SNIP{SIGA-Paper-Statements:thm:gi-WF-gamma0-of-bivalence-1}{%
\isa{\isaconst{AccBiv}\ {\isasymLongrightarrow}\ {\isasymemptyset}\ {\isasymturnstile}\ \isaconst{rga{\isachardot}{\kern0pt}trmWF}\ \isaconst{rga{\isachardot}{\kern0pt}trmNatD}\ \isaconst{rga{\isachardot}{\kern0pt}vOp}}%
}%
\SNIP{SIGA-Paper-Statements:thm:gi-not-AccBiv-0}{%
\isakeywordONE{thm}\isamarkupfalse%
\ gi{\isacharunderscore}{\kern0pt}not{\isacharunderscore}{\kern0pt}AccBiv%
\isanewline%
}%
\SNIP{SIGA-Paper-Statements:thm:gi-not-AccBiv-1}{%
\isa{{\isasymnot}\ \isaconst{AccBiv}}%
}%
\SNIP{SIGA-Paper-Statements:thm:gi-not-WF-above-pw-0}{%
\isakeywordONE{thm}\isamarkupfalse%
\ gi{\isacharunderscore}{\kern0pt}not{\isacharunderscore}{\kern0pt}WF{\isacharunderscore}{\kern0pt}above{\isacharunderscore}{\kern0pt}pw%
\isanewline%
}%
\SNIP{SIGA-Paper-Statements:thm:gi-not-WF-above-pw-1}{%
\isa{{\isasymlbrakk}\isaconst{Syntax{\isacharunderscore}{\kern0pt}Term{\isachardot}{\kern0pt}closed}\ \isavar{D}{\isacharsemicolon}{\kern0pt}\ \isaconst{veb{\isacharunderscore}{\kern0pt}valid}\ \isavar{x}{\isacharsemicolon}{\kern0pt}\ \isaconst{veb{\isacharunderscore}{\kern0pt}le}\ \isaconst{rga{\isachardot}{\kern0pt}veb{\isacharunderscore}{\kern0pt}pw}\ \isavar{x}{\isacharsemicolon}{\kern0pt}\ \isaconst{rga{\isachardot}{\kern0pt}omv}\ {\isacharparenleft}{\kern0pt}\isavar{D}\ \isactrlbold {\isasymcdot}\ {\isacharparenleft}{\kern0pt}\isactrlbold n\isaconst{veb{\isacharunderscore}{\kern0pt}code}\ \isavar{x}{\isacharparenright}{\kern0pt}{\isacharparenright}{\kern0pt}\ {\isasymlbrace}\isaconst{True}{\isasymrbrace}{\isasymrbrakk}\ {\isasymLongrightarrow}\ {\isasymnot}\ {\isasymemptyset}\ {\isasymturnstile}\ \isaconst{rga{\isachardot}{\kern0pt}trmWF}\ \isavar{D}\ \isaconst{rga{\isachardot}{\kern0pt}vOp}}%
}%
\SNIP{SIGA-Paper-Statements:thm:gi-stage-sound-below-pw-0}{%
\isakeywordONE{thm}\isamarkupfalse%
\ gi{\isacharunderscore}{\kern0pt}stage{\isacharunderscore}{\kern0pt}sound{\isacharunderscore}{\kern0pt}below{\isacharunderscore}{\kern0pt}pw%
\isanewline%
}%
\SNIP{SIGA-Paper-Statements:thm:gi-stage-sound-below-pw-1}{%
\isa{{\isasymemptyset}\ {\isasymturnstile}\ \isavar{c}\ {\isasymLongrightarrow}\ {\isasymexists}\isabound{n}\ \isabound{k}{\isachardot}{\kern0pt}\ \isaconst{rga{\isachardot}{\kern0pt}omvS}\ {\isacharparenleft}{\kern0pt}\isaconst{rga{\isachardot}{\kern0pt}vst}\ \isabound{n}\ \isabound{k}\ \isaconst{rga{\isachardot}{\kern0pt}veb{\isacharunderscore}{\kern0pt}w}{\isacharparenright}{\kern0pt}\ \isavar{c}\ {\isasymlbrace}\isaconst{True}{\isasymrbrace}\ {\isasymand}\ \isaconst{veb{\isacharunderscore}{\kern0pt}lt}\ {\isacharparenleft}{\kern0pt}\isaconst{rga{\isachardot}{\kern0pt}vst}\ \isabound{n}\ \isabound{k}\ \isaconst{rga{\isachardot}{\kern0pt}veb{\isacharunderscore}{\kern0pt}w}{\isacharparenright}{\kern0pt}\ {\isacharparenleft}{\kern0pt}\isaconst{VPhi}\ {\isacharparenleft}{\kern0pt}\isaconst{vfin}\ {\isacharparenleft}{\kern0pt}\isaconst{Suc}\ \isabound{n}{\isacharparenright}{\kern0pt}{\isacharparenright}{\kern0pt}\ \isaconst{VZ}\ \isaconst{VZ}{\isacharparenright}{\kern0pt}\ {\isasymand}\ \isaconst{veb{\isacharunderscore}{\kern0pt}lt}\ {\isacharparenleft}{\kern0pt}\isaconst{VPhi}\ {\isacharparenleft}{\kern0pt}\isaconst{vfin}\ {\isacharparenleft}{\kern0pt}\isaconst{Suc}\ \isabound{n}{\isacharparenright}{\kern0pt}{\isacharparenright}{\kern0pt}\ \isaconst{VZ}\ \isaconst{VZ}{\isacharparenright}{\kern0pt}\ \isaconst{rga{\isachardot}{\kern0pt}veb{\isacharunderscore}{\kern0pt}pw}}%
}%
\SNIP{SIGA-Paper-Statements:context:sgv-exG+4-0}{%
\isakeywordONE{context}\isamarkupfalse%
\ sgv{\isacharunderscore}{\kern0pt}exG%
}%
\SNIP{SIGA-Paper-Statements:thm:sgv-RCall-main-0}{%
\isakeywordONE{thm}\isamarkupfalse%
\ sgv{\isacharunderscore}{\kern0pt}RCall{\isacharunderscore}{\kern0pt}main%
\isanewline%
}%
\SNIP{SIGA-Paper-Statements:thm:sgv-RCall-main-1}{%
\isa{{\isasymlbrakk}\isaconst{wfcW}\ {\isacharparenleft}{\kern0pt}\isaconst{wftx}\ \isafree{E}{\isacharparenright}{\kern0pt}\ \isavar{{\isasymGamma}}{\isacharsemicolon}{\kern0pt}\ \isaconst{wft}\ \isavar{c}{\isacharsemicolon}{\kern0pt}\ \isavar{{\isasymGamma}}\ {\isasymturnstile}\ \isavar{c}\ \isactrlbold N{\isacharsemicolon}{\kern0pt}\ \isavar{{\isasymGamma}}\ {\isasymturnstile}\ \isaconst{vAcc}\ \isactrlbold {\isasymcdot}\ \isavar{c}{\isasymrbrakk}\ {\isasymLongrightarrow}\ \isavar{{\isasymGamma}}\ {\isasymturnstile}\ \isaconst{sgv{\isacharunderscore}{\kern0pt}RCs}\ \isavar{c}}%
}%
\SNIP{SIGA-Paper-Statements:thm:sgv-RC-of-acc-0}{%
\isakeywordONE{thm}\isamarkupfalse%
\ sgv{\isacharunderscore}{\kern0pt}RC{\isacharunderscore}{\kern0pt}of{\isacharunderscore}{\kern0pt}acc%
\isanewline%
}%
\SNIP{SIGA-Paper-Statements:thm:sgv-RC-of-acc-1}{%
\isa{{\isasymlbrakk}\isaconst{wfcW}\ {\isacharparenleft}{\kern0pt}\isaconst{wftx}\ \isafree{E}{\isacharparenright}{\kern0pt}\ \isavar{{\isasymGamma}}{\isacharsemicolon}{\kern0pt}\ \isaconst{wft}\ \isavar{c}{\isacharsemicolon}{\kern0pt}\ \isaconst{wft}\ \isavar{d}{\isacharsemicolon}{\kern0pt}\ \isavar{{\isasymGamma}}\ {\isasymturnstile}\ \isavar{c}\ \isactrlbold N{\isacharsemicolon}{\kern0pt}\ \isavar{{\isasymGamma}}\ {\isasymturnstile}\ \isavar{d}\ \isactrlbold N{\isacharsemicolon}{\kern0pt}\ \isavar{{\isasymGamma}}\ {\isasymturnstile}\ \isaconst{vAcc}\ \isactrlbold {\isasymcdot}\ \isavar{c}{\isacharsemicolon}{\kern0pt}\ \isavar{{\isasymGamma}}\ {\isasymturnstile}\ \isaconst{vAcc}\ \isactrlbold {\isasymcdot}\ \isavar{d}{\isasymrbrakk}\ {\isasymLongrightarrow}\ \isavar{{\isasymGamma}}\ {\isasymturnstile}\ \isaconst{RC}\ \isavar{c}\ \isavar{d}}%
}%
\SNIP{SIGA-Paper-Statements:thm:sgv-accbiv-R-0}{%
\isakeywordONE{thm}\isamarkupfalse%
\ sgv{\isacharunderscore}{\kern0pt}accbiv{\isacharunderscore}{\kern0pt}R%
\isanewline%
}%
\SNIP{SIGA-Paper-Statements:thm:sgv-accbiv-R-1}{%
\isa{\isaconst{gcalc{\isacharunderscore}{\kern0pt}accbiv}\ {\isacharparenleft}{\kern0pt}{\isasymVdash}{\isacharparenright}{\kern0pt}\ \isaconst{vOp}}%
}%
\SNIP{SIGA-Paper-Statements:thm:sgv-lgen-hyp-holds-0}{%
\isakeywordONE{thm}\isamarkupfalse%
\ sgv{\isacharunderscore}{\kern0pt}lgen{\isacharunderscore}{\kern0pt}hyp{\isacharunderscore}{\kern0pt}holds%
\isanewline%
}%
\SNIP{SIGA-Paper-Statements:thm:sgv-lgen-hyp-holds-1}{%
\isa{\isaconst{sgv{\isacharunderscore}{\kern0pt}lgen{\isacharunderscore}{\kern0pt}hyp}\ \isafree{slt}\ \isafree{sR}\ \isafree{E}\ \isafree{ar}\ \isafree{lv}\ \isafree{ante}\ \isafree{X}\ \isafree{kV}}%
}%
\SNIP{SIGA-Paper-Statements:context:giv-calc-0}{%
\isakeywordONE{context}\isamarkupfalse%
\ giv{\isacharunderscore}{\kern0pt}calc%
}%
\SNIP{SIGA-Paper-Statements:thm:giv-WF-gamma0-0}{%
\isakeywordONE{thm}\isamarkupfalse%
\ giv{\isacharunderscore}{\kern0pt}WF{\isacharunderscore}{\kern0pt}gamma{\isadigit{0}}%
\isanewline%
}%
\SNIP{SIGA-Paper-Statements:thm:giv-WF-gamma0-1}{%
\isa{\isaconst{prf{\isacharunderscore}{\kern0pt}derives{\isachardot}{\kern0pt}entails}\ {\isacharparenleft}{\kern0pt}\isaconst{givR}\ \isaconst{rga{\isachardot}{\kern0pt}vOp}{\isacharparenright}{\kern0pt}\ {\isasymemptyset}\ {\isacharparenleft}{\kern0pt}\isaconst{rga{\isachardot}{\kern0pt}trmWF}\ \isaconst{rga{\isachardot}{\kern0pt}trmNatD}\ \isaconst{rga{\isachardot}{\kern0pt}vOp}{\isacharparenright}{\kern0pt}}%
}%
\SNIP{SIGA-Paper-Statements:thm:giv-WF-gamma0-price-0}{%
\isakeywordONE{thm}\isamarkupfalse%
\ giv{\isacharunderscore}{\kern0pt}WF{\isacharunderscore}{\kern0pt}gamma{\isadigit{0}}{\isacharunderscore}{\kern0pt}price%
\isanewline%
}%
\SNIP{SIGA-Paper-Statements:thm:giv-WF-gamma0-price-1}{%
\isa{{\isasymlbrakk}\isaconst{prf{\isacharunderscore}{\kern0pt}derives{\isachardot}{\kern0pt}entails}\ {\isacharparenleft}{\kern0pt}\isaconst{givR}\ \isaconst{rga{\isachardot}{\kern0pt}vOp}{\isacharparenright}{\kern0pt}\ \isavar{{\isasymGamma}}\ \isavar{c}{\isacharsemicolon}{\kern0pt}\ \isaconst{wfc}\ \isavar{{\isasymGamma}}{\isacharsemicolon}{\kern0pt}\ {\isasymAnd}\isabound{g}{\isachardot}{\kern0pt}\ \isabound{g}\ {\isacharbar}{\kern0pt}{\isasymin}{\isacharbar}{\kern0pt}\ \isavar{{\isasymGamma}}\ {\isasymLongrightarrow}\ \isaconst{rga{\isachardot}{\kern0pt}omv}\ \isabound{g}\ {\isasymlbrace}\isaconst{True}{\isasymrbrace}{\isasymrbrakk}\ {\isasymLongrightarrow}\ \isaconst{rga{\isachardot}{\kern0pt}omv}\ \isavar{c}\ {\isasymlbrace}\isaconst{True}{\isasymrbrace}\isasep\isanewline
}%
\SNIP{SIGA-Paper-Statements:thm:giv-WF-gamma0-price-2}{%
{\isasymnot}\ \isaconst{prf{\isacharunderscore}{\kern0pt}derives{\isachardot}{\kern0pt}entails}\ {\isacharparenleft}{\kern0pt}\isaconst{givR}\ \isaconst{rga{\isachardot}{\kern0pt}vOp}{\isacharparenright}{\kern0pt}\ {\isasymemptyset}\ {\isacharparenleft}{\kern0pt}\isactrlbold {\isadigit{0}}\ \isactrlbold {\isacharequal}{\kern0pt}\ \isactrlbold {\isadigit{1}}{\isacharparenright}{\kern0pt}\isasep\isanewline
}%
\SNIP{SIGA-Paper-Statements:thm:giv-WF-gamma0-price-3}{%
\isaconst{prf{\isacharunderscore}{\kern0pt}derives{\isachardot}{\kern0pt}entails}\ {\isacharparenleft}{\kern0pt}\isaconst{givR}\ \isaconst{rga{\isachardot}{\kern0pt}vOp}{\isacharparenright}{\kern0pt}\ {\isasymemptyset}\ {\isacharparenleft}{\kern0pt}\isaconst{rga{\isachardot}{\kern0pt}trmWF}\ \isaconst{rga{\isachardot}{\kern0pt}trmNatD}\ \isaconst{rga{\isachardot}{\kern0pt}vOp}{\isacharparenright}{\kern0pt}}%
}%
\SNIP{SIGA-Paper-Statements:context:rga+47-0}{%
\isakeywordONE{context}\isamarkupfalse%
\ rga%
}%
\SNIP{SIGA-Paper-Statements:thm:omvS-all-inst-0}{%
\isakeywordONE{thm}\isamarkupfalse%
\ omvS{\isacharunderscore}{\kern0pt}all{\isacharunderscore}{\kern0pt}inst%
\isanewline%
}%
\SNIP{SIGA-Paper-Statements:thm:omvS-all-inst-1}{%
\isa{\isaconst{omvS}\ \isavar{{\isasymbeta}}\ {\isacharparenleft}{\kern0pt}\isactrlbold A\ \isactrlbold {\isasymcdot}\ {\isacharparenleft}{\kern0pt}\isactrlbold {\isasymlambda}\isavar{b}{\isacharparenright}{\kern0pt}{\isacharparenright}{\kern0pt}\ {\isasymlbrace}\isaconst{True}{\isasymrbrace}\ {\isasymLongrightarrow}\ {\isasymexists}\isabound{{\isasymbeta}{\isacharprime}{\kern0pt}}{\isachardot}{\kern0pt}\ \isaconst{veb{\isacharunderscore}{\kern0pt}valid}\ \isabound{{\isasymbeta}{\isacharprime}{\kern0pt}}\ {\isasymand}\ \isaconst{veb{\isacharunderscore}{\kern0pt}lt}\ \isabound{{\isasymbeta}{\isacharprime}{\kern0pt}}\ \isavar{{\isasymbeta}}\ {\isasymand}\ \isaconst{omvS}\ \isabound{{\isasymbeta}{\isacharprime}{\kern0pt}}\ {\isacharparenleft}{\kern0pt}\isaconst{bsub}\ {\isacharparenleft}{\kern0pt}\isactrlbold n\isavar{y}{\isacharparenright}{\kern0pt}\ \isavar{b}{\isacharparenright}{\kern0pt}\ {\isasymlbrace}\isaconst{True}{\isasymrbrace}}%
}%
\SNIP{SIGA-Paper-Statements:thm:omvS-guard-or-0}{%
\isakeywordONE{thm}\isamarkupfalse%
\ omvS{\isacharunderscore}{\kern0pt}guard{\isacharunderscore}{\kern0pt}or%
\isanewline%
}%
\SNIP{SIGA-Paper-Statements:thm:omvS-guard-or-1}{%
\isa{{\isasymlbrakk}\isaconst{omvS}\ \isavar{{\isasymbeta}}\ {\isacharparenleft}{\kern0pt}\isactrlbold {\isasymnot}\isavar{g}\ \isactrlbold {\isasymor}\ \isavar{b}{\isacharparenright}{\kern0pt}\ {\isasymlbrace}\isaconst{True}{\isasymrbrace}{\isacharsemicolon}{\kern0pt}\ \isaconst{omv}\ \isavar{g}\ {\isasymlbrace}\isaconst{True}{\isasymrbrace}{\isasymrbrakk}\ {\isasymLongrightarrow}\ {\isasymexists}\isabound{{\isasymbeta}{\isacharprime}{\kern0pt}}{\isachardot}{\kern0pt}\ \isaconst{veb{\isacharunderscore}{\kern0pt}valid}\ \isabound{{\isasymbeta}{\isacharprime}{\kern0pt}}\ {\isasymand}\ \isaconst{veb{\isacharunderscore}{\kern0pt}lt}\ \isabound{{\isasymbeta}{\isacharprime}{\kern0pt}}\ \isavar{{\isasymbeta}}\ {\isasymand}\ \isaconst{omvS}\ \isabound{{\isasymbeta}{\isacharprime}{\kern0pt}}\ \isavar{b}\ {\isasymlbrace}\isaconst{True}{\isasymrbrace}}%
}%
\SNIP{SIGA-Paper-Statements:thm:acc-stage-ge-0}{%
\isakeywordONE{thm}\isamarkupfalse%
\ acc{\isacharunderscore}{\kern0pt}stage{\isacharunderscore}{\kern0pt}ge%
\isanewline%
}%
\SNIP{SIGA-Paper-Statements:thm:acc-stage-ge-1}{%
\isa{{\isasymlbrakk}\isaconst{veb{\isacharunderscore}{\kern0pt}valid}\ \isavar{x}{\isacharsemicolon}{\kern0pt}\ \isaconst{omvS}\ \isavar{s}\ {\isacharparenleft}{\kern0pt}\isaconst{vAcc}\ \isactrlbold {\isasymcdot}\ {\isacharparenleft}{\kern0pt}\isactrlbold n\isaconst{veb{\isacharunderscore}{\kern0pt}code}\ \isavar{x}{\isacharparenright}{\kern0pt}{\isacharparenright}{\kern0pt}\ {\isasymlbrace}\isaconst{True}{\isasymrbrace}{\isasymrbrakk}\ {\isasymLongrightarrow}\ \isaconst{veb{\isacharunderscore}{\kern0pt}le}\ \isavar{x}\ \isavar{s}}%
}%
\SNIP{SIGA-Paper-Statements:context:sdt-tab-0}{%
\isakeywordONE{context}\isamarkupfalse%
\ sdt{\isacharunderscore}{\kern0pt}tab%
}%
\SNIP{SIGA-Paper-Statements:thm:sdt-I-tr-0}{%
\isakeywordONE{thm}\isamarkupfalse%
\ sdt{\isacharunderscore}{\kern0pt}I{\isacharunderscore}{\kern0pt}tr%
\isanewline%
}%
\SNIP{SIGA-Paper-Statements:thm:sdt-I-tr-1}{%
\isa{{\isasymlbrakk}\isaconst{gcalc}\ \isavar{ent}{\isacharsemicolon}{\kern0pt}\ \isaconst{sdt{\isacharunderscore}{\kern0pt}decided}\ \isavar{ent}{\isacharsemicolon}{\kern0pt}\ \isavar{k}\ {\isasymin}\ \isafree{E}{\isacharsemicolon}{\kern0pt}\ \isaconst{length}\ \isavar{ts}\ {\isacharequal}{\kern0pt}\ \isafree{ar}\ \isavar{k}{\isacharsemicolon}{\kern0pt}\ \isaconst{wftx}\ \isafree{E}\ {\isacharparenleft}{\kern0pt}\isaconst{sri{\isacharunderscore}{\kern0pt}F}\ \isavar{k}\ \isavar{ts}\ \isavar{b}{\isacharparenright}{\kern0pt}{\isacharsemicolon}{\kern0pt}\ {\isasymforall}\isabound{t}{\isasymin}\isaconst{set}\ \isavar{ts}{\isachardot}{\kern0pt}\ \isavar{ent}\ {\isacharparenleft}{\kern0pt}\isaconst{sdt{\isacharunderscore}{\kern0pt}trS}\ \isavar{{\isasymGamma}}{\isacharparenright}{\kern0pt}\ {\isacharparenleft}{\kern0pt}\isaconst{sdt{\isacharunderscore}{\kern0pt}tr}\ {\isacharparenleft}{\kern0pt}\isabound{t}\ \isactrlbold N{\isacharparenright}{\kern0pt}{\isacharparenright}{\kern0pt}{\isacharsemicolon}{\kern0pt}\ \isavar{ent}\ {\isacharparenleft}{\kern0pt}\isaconst{sdt{\isacharunderscore}{\kern0pt}trS}\ {\isacharparenleft}{\kern0pt}\isafree{ante}\ \isavar{k}\ \isavar{ts}\ {\isasymtriangleright}\ \isavar{{\isasymGamma}}{\isacharparenright}{\kern0pt}{\isacharparenright}{\kern0pt}\ {\isacharparenleft}{\kern0pt}\isaconst{sdt{\isacharunderscore}{\kern0pt}tr}\ \isavar{b}{\isacharparenright}{\kern0pt}{\isasymrbrakk}\ {\isasymLongrightarrow}\ \isavar{ent}\ {\isacharparenleft}{\kern0pt}\isaconst{sdt{\isacharunderscore}{\kern0pt}trS}\ \isavar{{\isasymGamma}}{\isacharparenright}{\kern0pt}\ {\isacharparenleft}{\kern0pt}\isaconst{sdt{\isacharunderscore}{\kern0pt}tr}\ {\isacharparenleft}{\kern0pt}\isaconst{sri{\isacharunderscore}{\kern0pt}F}\ \isavar{k}\ \isavar{ts}\ \isavar{b}{\isacharparenright}{\kern0pt}{\isacharparenright}{\kern0pt}}%
}%
\SNIP{SIGA-Paper-Statements:thm:sdt-E-tr-0}{%
\isakeywordONE{thm}\isamarkupfalse%
\ sdt{\isacharunderscore}{\kern0pt}E{\isacharunderscore}{\kern0pt}tr%
\isanewline%
}%
\SNIP{SIGA-Paper-Statements:thm:sdt-E-tr-1}{%
\isa{{\isasymlbrakk}\isaconst{gcalc}\ \isavar{ent}{\isacharsemicolon}{\kern0pt}\ \isavar{k}\ {\isasymin}\ \isafree{E}{\isacharsemicolon}{\kern0pt}\ \isaconst{length}\ \isavar{ts}\ {\isacharequal}{\kern0pt}\ \isafree{ar}\ \isavar{k}{\isacharsemicolon}{\kern0pt}\ \isaconst{wftx}\ \isafree{E}\ {\isacharparenleft}{\kern0pt}\isaconst{sri{\isacharunderscore}{\kern0pt}F}\ \isavar{k}\ \isavar{ts}\ \isavar{b}{\isacharparenright}{\kern0pt}{\isacharsemicolon}{\kern0pt}\ \isavar{ent}\ {\isacharparenleft}{\kern0pt}\isaconst{sdt{\isacharunderscore}{\kern0pt}trS}\ \isavar{{\isasymGamma}}{\isacharparenright}{\kern0pt}\ {\isacharparenleft}{\kern0pt}\isaconst{sdt{\isacharunderscore}{\kern0pt}tr}\ {\isacharparenleft}{\kern0pt}\isaconst{sri{\isacharunderscore}{\kern0pt}F}\ \isavar{k}\ \isavar{ts}\ \isavar{b}{\isacharparenright}{\kern0pt}{\isacharparenright}{\kern0pt}{\isacharsemicolon}{\kern0pt}\ \isavar{ent}\ {\isacharparenleft}{\kern0pt}\isaconst{sdt{\isacharunderscore}{\kern0pt}trS}\ \isavar{{\isasymGamma}}{\isacharparenright}{\kern0pt}\ {\isacharparenleft}{\kern0pt}\isaconst{sdt{\isacharunderscore}{\kern0pt}tr}\ {\isacharparenleft}{\kern0pt}\isafree{ante}\ \isavar{k}\ \isavar{ts}{\isacharparenright}{\kern0pt}{\isacharparenright}{\kern0pt}{\isasymrbrakk}\ {\isasymLongrightarrow}\ \isavar{ent}\ {\isacharparenleft}{\kern0pt}\isaconst{sdt{\isacharunderscore}{\kern0pt}trS}\ \isavar{{\isasymGamma}}{\isacharparenright}{\kern0pt}\ {\isacharparenleft}{\kern0pt}\isaconst{sdt{\isacharunderscore}{\kern0pt}tr}\ \isavar{b}{\isacharparenright}{\kern0pt}}%
}%
\SNIP{SIGA-Paper-Statements:thm:sdt-tr-posR-0}{%
\isakeywordONE{thm}\isamarkupfalse%
\ sdt{\isacharunderscore}{\kern0pt}tr{\isacharunderscore}{\kern0pt}posR%
\isanewline%
}%
\SNIP{SIGA-Paper-Statements:thm:sdt-tr-posR-1}{%
\isa{\isaconst{sgf{\isacharunderscore}{\kern0pt}posR}\ \isavar{k}\ \isavar{t}\ {\isasymLongrightarrow}\ \isaconst{sgf{\isacharunderscore}{\kern0pt}posR}\ \isavar{k}\ {\isacharparenleft}{\kern0pt}\isaconst{sdt{\isacharunderscore}{\kern0pt}tr}\ \isavar{t}{\isacharparenright}{\kern0pt}\isasep\isanewline
}%
\SNIP{SIGA-Paper-Statements:thm:sdt-tr-posR-2}{%
\isaconst{sgf{\isacharunderscore}{\kern0pt}negR}\ \isavar{k}\ \isavar{t}\ {\isasymLongrightarrow}\ \isaconst{sgf{\isacharunderscore}{\kern0pt}negR}\ \isavar{k}\ {\isacharparenleft}{\kern0pt}\isaconst{sdt{\isacharunderscore}{\kern0pt}tr}\ \isavar{t}{\isacharparenright}{\kern0pt}}%
}%
\SNIP{SIGA-Paper-Statements:context:sri-host+11-0}{%
\isakeywordONE{context}\isamarkupfalse%
\ sri{\isacharunderscore}{\kern0pt}host%
}%
\SNIP{SIGA-Paper-Statements:thm:sdt-host-into-0}{%
\isakeywordONE{thm}\isamarkupfalse%
\ sdt{\isacharunderscore}{\kern0pt}host{\isacharunderscore}{\kern0pt}into%
\isanewline%
}%
\SNIP{SIGA-Paper-Statements:thm:sdt-host-into-1}{%
\isa{{\isasymlbrakk}\isaconst{gcalc{\isacharunderscore}{\kern0pt}sig{\isacharunderscore}{\kern0pt}nind}\ {\isacharparenleft}{\kern0pt}\isaconst{wftx}\ \isafree{E}{\isacharparenright}{\kern0pt}\ {\isacharparenleft}{\kern0pt}\isaconst{hstepx}\ \isafree{E}{\isacharparenright}{\kern0pt}\ \isavar{J}{\isacharsemicolon}{\kern0pt}\ {\isasymAnd}\isabound{H}\ \isabound{k}\ \isabound{ts}\ \isabound{b}{\isachardot}{\kern0pt}\ {\isasymlbrakk}\isabound{k}\ {\isasymin}\ \isafree{E}{\isacharsemicolon}{\kern0pt}\ \isaconst{length}\ \isabound{ts}\ {\isacharequal}{\kern0pt}\ \isafree{ar}\ \isabound{k}{\isacharsemicolon}{\kern0pt}\ \isaconst{wftx}\ \isafree{E}\ {\isacharparenleft}{\kern0pt}\isaconst{sri{\isacharunderscore}{\kern0pt}F}\ \isabound{k}\ \isabound{ts}\ \isabound{b}{\isacharparenright}{\kern0pt}{\isacharsemicolon}{\kern0pt}\ {\isasymforall}\isabound{t}{\isasymin}\isaconst{set}\ \isabound{ts}{\isachardot}{\kern0pt}\ \isavar{J}\ \isabound{H}\ {\isacharparenleft}{\kern0pt}\isabound{t}\ \isactrlbold N{\isacharparenright}{\kern0pt}{\isacharsemicolon}{\kern0pt}\ \isavar{J}\ {\isacharparenleft}{\kern0pt}\isafree{ante}\ \isabound{k}\ \isabound{ts}\ {\isasymtriangleright}\ \isabound{H}{\isacharparenright}{\kern0pt}\ \isabound{b}{\isasymrbrakk}\ {\isasymLongrightarrow}\ \isavar{J}\ \isabound{H}\ {\isacharparenleft}{\kern0pt}\isaconst{sri{\isacharunderscore}{\kern0pt}F}\ \isabound{k}\ \isabound{ts}\ \isabound{b}{\isacharparenright}{\kern0pt}{\isacharsemicolon}{\kern0pt}\ {\isasymAnd}\isabound{H}\ \isabound{k}\ \isabound{ts}\ \isabound{b}{\isachardot}{\kern0pt}\ {\isasymlbrakk}\isabound{k}\ {\isasymin}\ \isafree{E}{\isacharsemicolon}{\kern0pt}\ \isaconst{length}\ \isabound{ts}\ {\isacharequal}{\kern0pt}\ \isafree{ar}\ \isabound{k}{\isacharsemicolon}{\kern0pt}\ \isaconst{wftx}\ \isafree{E}\ {\isacharparenleft}{\kern0pt}\isaconst{sri{\isacharunderscore}{\kern0pt}F}\ \isabound{k}\ \isabound{ts}\ \isabound{b}{\isacharparenright}{\kern0pt}{\isacharsemicolon}{\kern0pt}\ \isavar{J}\ \isabound{H}\ {\isacharparenleft}{\kern0pt}\isaconst{sri{\isacharunderscore}{\kern0pt}F}\ \isabound{k}\ \isabound{ts}\ \isabound{b}{\isacharparenright}{\kern0pt}{\isacharsemicolon}{\kern0pt}\ \isavar{J}\ \isabound{H}\ {\isacharparenleft}{\kern0pt}\isafree{ante}\ \isabound{k}\ \isabound{ts}{\isacharparenright}{\kern0pt}{\isasymrbrakk}\ {\isasymLongrightarrow}\ \isavar{J}\ \isabound{H}\ \isabound{b}{\isacharsemicolon}{\kern0pt}\ {\isasymAnd}\isabound{P}\ \isabound{H}\ \isabound{c}{\isachardot}{\kern0pt}\ {\isasymlbrakk}\isafree{X}\ \isabound{P}\ \isabound{H}\ \isabound{c}{\isacharsemicolon}{\kern0pt}\ \isaconst{kS{\isachardot}{\kern0pt}valid}\ \isabound{P}{\isacharsemicolon}{\kern0pt}\ {\isasymAnd}\isabound{H{\isacharprime}{\kern0pt}}\ \isabound{c{\isacharprime}{\kern0pt}}{\isachardot}{\kern0pt}\ \isabound{P}\ {\isasymC}{\isasymlbrakk}\isabound{H{\isacharprime}{\kern0pt}}\ {\isasymturnstile}\ \isabound{c{\isacharprime}{\kern0pt}}{\isasymrbrakk}\ {\isasymLongrightarrow}\ \isavar{J}\ \isabound{H{\isacharprime}{\kern0pt}}\ \isabound{c{\isacharprime}{\kern0pt}}{\isasymrbrakk}\ {\isasymLongrightarrow}\ \isavar{J}\ \isabound{H}\ \isabound{c}{\isacharsemicolon}{\kern0pt}\ \isaconst{kS{\isachardot}{\kern0pt}valid}\ \isavar{P}{\isacharsemicolon}{\kern0pt}\ \isavar{P}\ {\isasymC}{\isasymlbrakk}\isavar{H}\ {\isasymturnstile}\ \isavar{c}{\isasymrbrakk}{\isasymrbrakk}\ {\isasymLongrightarrow}\ \isavar{J}\ \isavar{H}\ \isavar{c}}%
}%
\SNIP{SIGA-Paper-Statements:context:sdt-host-0}{%
\isakeywordONE{context}\isamarkupfalse%
\ sdt{\isacharunderscore}{\kern0pt}host%
}%
\SNIP{SIGA-Paper-Statements:thm:sdt-embed-0}{%
\isakeywordONE{thm}\isamarkupfalse%
\ sdt{\isacharunderscore}{\kern0pt}embed%
\isanewline%
}%
\SNIP{SIGA-Paper-Statements:thm:sdt-embed-1}{%
\isa{{\isasymlbrakk}\isaconst{gcalc}\ \isavar{ent}{\isacharsemicolon}{\kern0pt}\ \isaconst{sdt{\isacharunderscore}{\kern0pt}decided}\ \isavar{ent}{\isacharsemicolon}{\kern0pt}\ {\isasymAnd}\isabound{P}\ \isabound{{\isasymGamma}}\ \isabound{c}{\isachardot}{\kern0pt}\ {\isasymlbrakk}\isafree{X}\ \isabound{P}\ \isabound{{\isasymGamma}}\ \isabound{c}{\isacharsemicolon}{\kern0pt}\ \isaconst{kS{\isachardot}{\kern0pt}valid}\ \isabound{P}{\isacharsemicolon}{\kern0pt}\ {\isasymAnd}\isabound{{\isasymGamma}{\isacharprime}{\kern0pt}}\ \isabound{c{\isacharprime}{\kern0pt}}{\isachardot}{\kern0pt}\ \isabound{P}\ {\isasymC}{\isasymlbrakk}\isabound{{\isasymGamma}{\isacharprime}{\kern0pt}}\ {\isasymturnstile}\ \isabound{c{\isacharprime}{\kern0pt}}{\isasymrbrakk}\ {\isasymLongrightarrow}\ \isavar{ent}\ {\isacharparenleft}{\kern0pt}\isaconst{sdt{\isacharunderscore}{\kern0pt}trS}\ \isabound{{\isasymGamma}{\isacharprime}{\kern0pt}}{\isacharparenright}{\kern0pt}\ {\isacharparenleft}{\kern0pt}\isaconst{sdt{\isacharunderscore}{\kern0pt}tr}\ \isabound{c{\isacharprime}{\kern0pt}}{\isacharparenright}{\kern0pt}{\isasymrbrakk}\ {\isasymLongrightarrow}\ \isavar{ent}\ {\isacharparenleft}{\kern0pt}\isaconst{sdt{\isacharunderscore}{\kern0pt}trS}\ \isabound{{\isasymGamma}}{\isacharparenright}{\kern0pt}\ {\isacharparenleft}{\kern0pt}\isaconst{sdt{\isacharunderscore}{\kern0pt}tr}\ \isabound{c}{\isacharparenright}{\kern0pt}{\isacharsemicolon}{\kern0pt}\ \isaconst{kS{\isachardot}{\kern0pt}valid}\ \isavar{P}{\isacharsemicolon}{\kern0pt}\ \isavar{P}\ {\isasymC}{\isasymlbrakk}\isavar{{\isasymGamma}}\ {\isasymturnstile}\ \isavar{c}{\isasymrbrakk}{\isasymrbrakk}\ {\isasymLongrightarrow}\ \isavar{ent}\ {\isacharparenleft}{\kern0pt}\isaconst{sdt{\isacharunderscore}{\kern0pt}trS}\ \isavar{{\isasymGamma}}{\isacharparenright}{\kern0pt}\ {\isacharparenleft}{\kern0pt}\isaconst{sdt{\isacharunderscore}{\kern0pt}tr}\ \isavar{c}{\isacharparenright}{\kern0pt}}%
}%
\SNIP{SIGA-Paper-Statements:context:sdt-hostR+2-0}{%
\isakeywordONE{context}\isamarkupfalse%
\ sdt{\isacharunderscore}{\kern0pt}hostR%
}%
\SNIP{SIGA-Paper-Statements:thm:sdt-embedR-0}{%
\isakeywordONE{thm}\isamarkupfalse%
\ sdt{\isacharunderscore}{\kern0pt}embedR%
\isanewline%
}%
\SNIP{SIGA-Paper-Statements:thm:sdt-embedR-1}{%
\isa{{\isasymlbrakk}\isaconst{gcalc{\isacharunderscore}{\kern0pt}gfix}\ \isavar{ent}{\isacharsemicolon}{\kern0pt}\ \isaconst{sdt{\isacharunderscore}{\kern0pt}decided}\ \isavar{ent}{\isacharsemicolon}{\kern0pt}\ \isavar{{\isasymGamma}}\ {\isasymturnstile}\ \isavar{c}{\isasymrbrakk}\ {\isasymLongrightarrow}\ \isavar{ent}\ {\isacharparenleft}{\kern0pt}\isaconst{sdt{\isacharunderscore}{\kern0pt}trS}\ \isavar{{\isasymGamma}}{\isacharparenright}{\kern0pt}\ {\isacharparenleft}{\kern0pt}\isaconst{sdt{\isacharunderscore}{\kern0pt}tr}\ \isavar{c}{\isacharparenright}{\kern0pt}}%
}%
\SNIP{SIGA-Paper-Statements:thm:sdt-embedR-langW-0}{%
\isakeywordONE{thm}\isamarkupfalse%
\ sdt{\isacharunderscore}{\kern0pt}embedR{\isacharunderscore}{\kern0pt}langW%
\isanewline%
}%
\SNIP{SIGA-Paper-Statements:thm:sdt-embedR-langW-1}{%
\isa{{\isasymlbrakk}\isaconst{gcalc{\isacharunderscore}{\kern0pt}gfix}\ \isavar{ent}{\isacharsemicolon}{\kern0pt}\ \isaconst{sdt{\isacharunderscore}{\kern0pt}decidedW}\ \isavar{ent}{\isacharsemicolon}{\kern0pt}\ \isavar{{\isasymGamma}}\ {\isasymturnstile}\ \isavar{c}{\isacharsemicolon}{\kern0pt}\ \isaconst{wfc}\ \isavar{{\isasymGamma}}{\isacharsemicolon}{\kern0pt}\ \isaconst{wft}\ \isavar{c}{\isasymrbrakk}\ {\isasymLongrightarrow}\ \isavar{ent}\ \isavar{{\isasymGamma}}\ \isavar{c}}%
}%
\SNIP{SIGA-Paper-Statements:thm:sdt-hostG-0}{%
\isakeywordONE{thm}\isamarkupfalse%
\ sdt{\isacharunderscore}{\kern0pt}hostG%
\isanewline%
}%
\SNIP{SIGA-Paper-Statements:thm:sdt-hostG-1}{%
\isa{\isaconst{sgf{\isacharunderscore}{\kern0pt}hostG}\ \isafree{slt}\ \isafree{sR}\ \isafree{E}\ \isafree{ar}\ \isafree{lv}\ \isafree{ante}\ \isaconst{sdt{\isacharunderscore}{\kern0pt}gfixR}\ \isafree{bnd}}%
}%
\SNIP{SIGA-Paper-Statements:context:rga+48-0}{%
\isakeywordONE{context}\isamarkupfalse%
\ rga%
}%
\SNIP{SIGA-Paper-Statements:thm:sdt-not-decidedW-of-sep-0}{%
\isakeywordONE{thm}\isamarkupfalse%
\ sdt{\isacharunderscore}{\kern0pt}not{\isacharunderscore}{\kern0pt}decidedW{\isacharunderscore}{\kern0pt}of{\isacharunderscore}{\kern0pt}sep%
\isanewline%
}%
\SNIP{SIGA-Paper-Statements:thm:sdt-not-decidedW-of-sep-1}{%
\isa{{\isasymlbrakk}\isaconst{sdt{\isacharunderscore}{\kern0pt}tab}\ \isavar{slt}\ \isavar{sR}\ \isavar{E}\ \isavar{ar}\ \isavar{lv}\ \isavar{ante}{\isacharsemicolon}{\kern0pt}\ \isaconst{prf{\isacharunderscore}{\kern0pt}derives{\isachardot}{\kern0pt}entails}\ {\isacharparenleft}{\kern0pt}\isaconst{sri{\isacharunderscore}{\kern0pt}host{\isachardot}{\kern0pt}sri{\isacharunderscore}{\kern0pt}derives}\ \isavar{E}\ \isavar{ar}\ \isavar{ante}\ {\isacharparenleft}{\kern0pt}\isaconst{sri{\isacharunderscore}{\kern0pt}tab{\isachardot}{\kern0pt}sdt{\isacharunderscore}{\kern0pt}gfixR}\ \isavar{E}{\isacharparenright}{\kern0pt}\ \isavar{bnd}{\isacharparenright}{\kern0pt}\ {\isasymemptyset}\ \isavar{c}{\isacharsemicolon}{\kern0pt}\ \isaconst{wft}\ \isavar{c}{\isacharsemicolon}{\kern0pt}\ {\isasymnot}\ \isaconst{prf{\isacharunderscore}{\kern0pt}derives{\isachardot}{\kern0pt}entails}\ \isaconst{gi{\isachardot}{\kern0pt}derives}\ {\isasymemptyset}\ \isavar{c}{\isasymrbrakk}\ {\isasymLongrightarrow}\ {\isasymnot}\ \isaconst{sri{\isacharunderscore}{\kern0pt}tab{\isachardot}{\kern0pt}sdt{\isacharunderscore}{\kern0pt}decidedW}\ \isavar{E}\ \isavar{ar}\ \isavar{ante}\ {\isacharparenleft}{\kern0pt}\isaconst{prf{\isacharunderscore}{\kern0pt}derives{\isachardot}{\kern0pt}entails}\ \isaconst{gi{\isachardot}{\kern0pt}derives}{\isacharparenright}{\kern0pt}}%
}%
\SNIP{SIGA-Paper-Statements:thm:sdq-T1-decW-0}{%
\isakeywordONE{thm}\isamarkupfalse%
\ sdq{\isacharunderscore}{\kern0pt}T{\isadigit{1}}{\isacharunderscore}{\kern0pt}decW%
\isanewline%
}%
\SNIP{SIGA-Paper-Statements:thm:sdq-T1-decW-1}{%
\isa{\isaconst{sri{\isacharunderscore}{\kern0pt}tab{\isachardot}{\kern0pt}sdt{\isacharunderscore}{\kern0pt}decidedW}\ {\isacharbraceleft}{\kern0pt}{\isadigit{1}}{\isadigit{0}}{\isacharbraceright}{\kern0pt}\ {\isacharparenleft}{\kern0pt}{\isasymlambda}{\isacharunderscore}{\kern0pt}{\isachardot}{\kern0pt}\ {\isadigit{1}}{\isacharparenright}{\kern0pt}\ \isaconst{sgv{\isacharunderscore}{\kern0pt}ante}\ {\isacharparenleft}{\kern0pt}\isaconst{prf{\isacharunderscore}{\kern0pt}derives{\isachardot}{\kern0pt}entails}\ {\isacharparenleft}{\kern0pt}\isaconst{giv{\isacharunderscore}{\kern0pt}calc{\isachardot}{\kern0pt}givR}\ \isaconst{vOp}{\isacharparenright}{\kern0pt}{\isacharparenright}{\kern0pt}}%
}%
\SNIP{SIGA-Paper-Statements:thm:sdq-c3-decW-0}{%
\isakeywordONE{thm}\isamarkupfalse%
\ sdq{\isacharunderscore}{\kern0pt}c{\isadigit{3}}{\isacharunderscore}{\kern0pt}decW%
\isanewline%
}%
\SNIP{SIGA-Paper-Statements:thm:sdq-c3-decW-1}{%
\isa{\isaconst{sri{\isacharunderscore}{\kern0pt}tab{\isachardot}{\kern0pt}sdt{\isacharunderscore}{\kern0pt}decidedW}\ {\isacharbraceleft}{\kern0pt}{\isadigit{1}}{\isadigit{0}}{\isacharcomma}{\kern0pt}\ {\isadigit{1}}{\isadigit{1}}{\isacharbraceright}{\kern0pt}\ \isaconst{c{\isadigit{3}}{\isacharunderscore}{\kern0pt}ar}\ \isaconst{c{\isadigit{3}}{\isacharunderscore}{\kern0pt}ante}\ {\isacharparenleft}{\kern0pt}\isaconst{prf{\isacharunderscore}{\kern0pt}derives{\isachardot}{\kern0pt}entails}\ \isaconst{itb{\isachardot}{\kern0pt}itb{\isacharunderscore}{\kern0pt}derives}{\isacharparenright}{\kern0pt}}%
}%
\SNIP{SIGA-Paper-Statements:thm:sdt-T1R-0}{%
\isakeywordONE{thm}\isamarkupfalse%
\ sdt{\isacharunderscore}{\kern0pt}T{\isadigit{1}}R%
\isanewline%
}%
\SNIP{SIGA-Paper-Statements:thm:sdt-T1R-1}{%
\isa{\isaconst{sgv{\isacharunderscore}{\kern0pt}exG}\ \isaconst{sri{\isacharunderscore}{\kern0pt}nlt}\ \isaconst{sri{\isacharunderscore}{\kern0pt}nR}\ {\isacharbraceleft}{\kern0pt}{\isadigit{1}}{\isadigit{0}}{\isacharbraceright}{\kern0pt}\ {\isacharparenleft}{\kern0pt}{\isasymlambda}{\isacharunderscore}{\kern0pt}{\isachardot}{\kern0pt}\ {\isadigit{1}}{\isacharparenright}{\kern0pt}\ {\isacharparenleft}{\kern0pt}{\isasymlambda}{\isacharunderscore}{\kern0pt}{\isachardot}{\kern0pt}\ {\isadigit{0}}{\isacharparenright}{\kern0pt}\ \isaconst{sgv{\isacharunderscore}{\kern0pt}ante}\ {\isacharparenleft}{\kern0pt}\isaconst{sri{\isacharunderscore}{\kern0pt}tab{\isachardot}{\kern0pt}sdt{\isacharunderscore}{\kern0pt}gfixR}\ {\isacharbraceleft}{\kern0pt}{\isadigit{1}}{\isadigit{0}}{\isacharbraceright}{\kern0pt}{\isacharparenright}{\kern0pt}\ {\isadigit{1}}{\isadigit{0}}}%
}%
\SNIP{SIGA-Paper-Statements:thm:sdt-c3R-0}{%
\isakeywordONE{thm}\isamarkupfalse%
\ sdt{\isacharunderscore}{\kern0pt}c{\isadigit{3}}R%
\isanewline%
}%
\SNIP{SIGA-Paper-Statements:thm:sdt-c3R-1}{%
\isa{\isaconst{c{\isadigit{3}}{\isacharunderscore}{\kern0pt}exG}\ \isaconst{sri{\isacharunderscore}{\kern0pt}nlt}\ \isaconst{sri{\isacharunderscore}{\kern0pt}nR}\ {\isacharbraceleft}{\kern0pt}{\isadigit{1}}{\isadigit{0}}{\isacharcomma}{\kern0pt}\ {\isadigit{1}}{\isadigit{1}}{\isacharbraceright}{\kern0pt}\ \isaconst{c{\isadigit{3}}{\isacharunderscore}{\kern0pt}ar}\ {\isacharparenleft}{\kern0pt}{\isasymlambda}{\isacharunderscore}{\kern0pt}{\isachardot}{\kern0pt}\ {\isadigit{0}}{\isacharparenright}{\kern0pt}\ \isaconst{c{\isadigit{3}}{\isacharunderscore}{\kern0pt}ante}\ {\isacharparenleft}{\kern0pt}\isaconst{sri{\isacharunderscore}{\kern0pt}tab{\isachardot}{\kern0pt}sdt{\isacharunderscore}{\kern0pt}gfixR}\ {\isacharbraceleft}{\kern0pt}{\isadigit{1}}{\isadigit{0}}{\isacharcomma}{\kern0pt}\ {\isadigit{1}}{\isadigit{1}}{\isacharbraceright}{\kern0pt}{\isacharparenright}{\kern0pt}\ {\isadigit{1}}{\isadigit{0}}\ {\isadigit{1}}{\isadigit{1}}}%
}%
\SNIP{SIGA-Paper-Statements:thm:sds-pred-localize-0}{%
\isakeywordONE{thm}\isamarkupfalse%
\ sds{\isacharunderscore}{\kern0pt}pred{\isacharunderscore}{\kern0pt}localize%
\isanewline%
}%
\SNIP{SIGA-Paper-Statements:thm:sds-pred-localize-1}{%
\isa{{\isasymlbrakk}\isaconst{prf{\isacharunderscore}{\kern0pt}derives{\isachardot}{\kern0pt}valid}\ {\isacharparenleft}{\kern0pt}\isaconst{sri{\isacharunderscore}{\kern0pt}host{\isachardot}{\kern0pt}sri{\isacharunderscore}{\kern0pt}derives}\ {\isacharbraceleft}{\kern0pt}{\isadigit{1}}{\isadigit{0}}{\isacharbraceright}{\kern0pt}\ {\isacharparenleft}{\kern0pt}{\isasymlambda}{\isacharunderscore}{\kern0pt}{\isachardot}{\kern0pt}\ {\isadigit{2}}{\isacharparenright}{\kern0pt}\ \isaconst{sgf{\isacharunderscore}{\kern0pt}pred{\isacharunderscore}{\kern0pt}ante}\ {\isacharparenleft}{\kern0pt}\isaconst{sri{\isacharunderscore}{\kern0pt}tab{\isachardot}{\kern0pt}sgf{\isacharunderscore}{\kern0pt}gfix}\ {\isacharbraceleft}{\kern0pt}{\isadigit{1}}{\isadigit{0}}{\isacharbraceright}{\kern0pt}\ {\isacharparenleft}{\kern0pt}{\isasymlambda}{\isacharunderscore}{\kern0pt}{\isachardot}{\kern0pt}\ {\isadigit{2}}{\isacharparenright}{\kern0pt}{\isacharparenright}{\kern0pt}\ \isavar{bnd}{\isacharparenright}{\kern0pt}\ \isavar{P}{\isacharsemicolon}{\kern0pt}\ \isavar{P}\ {\isasymC}{\isasymlbrakk}\isavar{{\isasymGamma}}\ {\isasymturnstile}\ \isavar{c}{\isasymrbrakk}{\isacharsemicolon}{\kern0pt}\ \isaconst{wfc}\ \isavar{{\isasymGamma}}{\isacharsemicolon}{\kern0pt}\ \isaconst{wft}\ \isavar{c}{\isacharsemicolon}{\kern0pt}\ {\isasymnot}\ \isaconst{prf{\isacharunderscore}{\kern0pt}derives{\isachardot}{\kern0pt}entails}\ \isaconst{gi{\isachardot}{\kern0pt}derives}\ \isavar{{\isasymGamma}}\ \isavar{c}{\isasymrbrakk}\ {\isasymLongrightarrow}\ {\isacharparenleft}{\kern0pt}{\isasymexists}\isabound{{\isasymGamma}{\isacharprime}{\kern0pt}}\ \isabound{c{\isacharprime}{\kern0pt}}{\isachardot}{\kern0pt}\ \isavar{P}\ {\isasymC}{\isasymlbrakk}\isabound{{\isasymGamma}{\isacharprime}{\kern0pt}}\ {\isasymturnstile}\ \isabound{c{\isacharprime}{\kern0pt}}{\isasymrbrakk}\ {\isasymand}\ {\isacharparenleft}{\kern0pt}{\isasymnot}\ \isaconst{sri{\isacharunderscore}{\kern0pt}tab{\isachardot}{\kern0pt}sds{\isacharunderscore}{\kern0pt}satS}\ {\isacharbraceleft}{\kern0pt}{\isadigit{1}}{\isadigit{0}}{\isacharbraceright}{\kern0pt}\ {\isacharparenleft}{\kern0pt}{\isasymlambda}{\isacharunderscore}{\kern0pt}{\isachardot}{\kern0pt}\ {\isadigit{2}}{\isacharparenright}{\kern0pt}\ \isabound{{\isasymGamma}{\isacharprime}{\kern0pt}}\ {\isasymor}\ {\isasymnot}\ \isaconst{sri{\isacharunderscore}{\kern0pt}tab{\isachardot}{\kern0pt}sds{\isacharunderscore}{\kern0pt}satA}\ {\isacharbraceleft}{\kern0pt}{\isadigit{1}}{\isadigit{0}}{\isacharbraceright}{\kern0pt}\ {\isacharparenleft}{\kern0pt}{\isasymlambda}{\isacharunderscore}{\kern0pt}{\isachardot}{\kern0pt}\ {\isadigit{2}}{\isacharparenright}{\kern0pt}\ \isabound{c{\isacharprime}{\kern0pt}}\ {\isadigit{0}}{\isacharparenright}{\kern0pt}{\isacharparenright}{\kern0pt}\ {\isasymor}\ {\isacharparenleft}{\kern0pt}{\isasymexists}\isabound{P{\isadigit{1}}}\ \isabound{H}\ \isabound{d}\ \isabound{P{\isadigit{2}}}{\isachardot}{\kern0pt}\ \isavar{P}\ {\isacharequal}{\kern0pt}\ \isabound{P{\isadigit{1}}}\ {\isacharat}{\kern0pt}\ {\isacharparenleft}{\kern0pt}\isabound{H}{\isacharcomma}{\kern0pt}\ \isabound{d}{\isacharparenright}{\kern0pt}\ {\isacharhash}{\kern0pt}\ \isabound{P{\isadigit{2}}}\ {\isasymand}\ \isaconst{sri{\isacharunderscore}{\kern0pt}tab{\isachardot}{\kern0pt}sds{\isacharunderscore}{\kern0pt}usub}\ {\isacharbraceleft}{\kern0pt}{\isadigit{1}}{\isadigit{0}}{\isacharbraceright}{\kern0pt}\ {\isacharparenleft}{\kern0pt}{\isasymlambda}{\isacharunderscore}{\kern0pt}{\isachardot}{\kern0pt}\ {\isadigit{2}}{\isacharparenright}{\kern0pt}\ \isabound{P{\isadigit{2}}}\ \isabound{H}\ \isabound{d}\ {\isasymand}\ {\isasymnot}\ \isaconst{sds{\isacharunderscore}{\kern0pt}host{\isachardot}{\kern0pt}sds{\isacharunderscore}{\kern0pt}derivesR}\ {\isacharbraceleft}{\kern0pt}{\isadigit{1}}{\isadigit{0}}{\isacharbraceright}{\kern0pt}\ {\isacharparenleft}{\kern0pt}{\isasymlambda}{\isacharunderscore}{\kern0pt}{\isachardot}{\kern0pt}\ {\isadigit{2}}{\isacharparenright}{\kern0pt}\ \isaconst{sgf{\isacharunderscore}{\kern0pt}pred{\isacharunderscore}{\kern0pt}ante}\ \isavar{bnd}\ \isabound{P{\isadigit{2}}}\ \isabound{H}\ \isabound{d}{\isacharparenright}{\kern0pt}}%
}%
\SNIP{SIGA-Paper-Statements:context:gi+9-0}{%
\isakeywordONE{context}\isamarkupfalse%
\ gi%
}%
\SNIP{SIGA-Paper-Statements:thm:sdt-dec-vacc-AccBiv-0}{%
\isakeywordONE{thm}\isamarkupfalse%
\ sdt{\isacharunderscore}{\kern0pt}dec{\isacharunderscore}{\kern0pt}vacc{\isacharunderscore}{\kern0pt}AccBiv%
\isanewline%
}%
\SNIP{SIGA-Paper-Statements:thm:sdt-dec-vacc-AccBiv-1}{%
\isa{{\isasymforall}\isabound{{\isasymDelta}}\ \isabound{d}{\isachardot}{\kern0pt}\ \isaconst{wfc}\ \isabound{{\isasymDelta}}\ {\isasymlongrightarrow}\ \isabound{{\isasymDelta}}\ {\isasymturnstile}\ \isabound{d}\ \isactrlbold N\ {\isasymlongrightarrow}\ \isabound{{\isasymDelta}}\ {\isasymturnstile}\ \isaconst{rga{\isachardot}{\kern0pt}vAcc}\ \isactrlbold {\isasymcdot}\ \isabound{d}\ \isactrlbold B\ {\isasymLongrightarrow}\ \isaconst{AccBiv}}%
}%
\SNIP{SIGA-Paper-Statements:context:gcalc-accbiv-0}{%
\isakeywordONE{context}\isamarkupfalse%
\ gcalc{\isacharunderscore}{\kern0pt}accbiv%
}%
\SNIP{SIGA-Paper-Statements:thm:sdq-acc-B-0}{%
\isakeywordONE{thm}\isamarkupfalse%
\ sdq{\isacharunderscore}{\kern0pt}acc{\isacharunderscore}{\kern0pt}B%
\isanewline%
}%
\SNIP{SIGA-Paper-Statements:thm:sdq-acc-B-1}{%
\isa{{\isasymlbrakk}\isaconst{wfc}\ \isavar{{\isasymDelta}}{\isacharsemicolon}{\kern0pt}\ \isavar{{\isasymDelta}}\ {\isasymturnstile}\ \isavar{d}\ \isactrlbold N{\isacharsemicolon}{\kern0pt}\ \isaconst{wft}\ \isafree{R}{\isasymrbrakk}\ {\isasymLongrightarrow}\ \isavar{{\isasymDelta}}\ {\isasymturnstile}\ \isaconst{rga{\isachardot}{\kern0pt}trmAcc}\ \isafree{R}\ \isactrlbold {\isasymcdot}\ \isavar{d}\ \isactrlbold B}%
}%
\SNIP{SIGA-Paper-Statements:context:sds-host+2-0}{%
\isakeywordONE{context}\isamarkupfalse%
\ sds{\isacharunderscore}{\kern0pt}host%
}%
\SNIP{SIGA-Paper-Statements:thm:sds-into-0}{%
\isakeywordONE{thm}\isamarkupfalse%
\ sds{\isacharunderscore}{\kern0pt}into%
\isanewline%
}%
\SNIP{SIGA-Paper-Statements:thm:sds-into-1}{%
\isa{{\isasymlbrakk}\isaconst{gcalc{\isacharunderscore}{\kern0pt}gfix}\ \isavar{ent}{\isacharsemicolon}{\kern0pt}\ \isaconst{sdt{\isacharunderscore}{\kern0pt}decided}\ \isavar{ent}{\isacharsemicolon}{\kern0pt}\ \isaconst{sds{\isacharunderscore}{\kern0pt}valid}\ \isavar{P}{\isacharsemicolon}{\kern0pt}\ \isavar{P}\ {\isasymC}{\isasymlbrakk}\isavar{H}\ {\isasymturnstile}\ \isavar{c}{\isasymrbrakk}{\isasymrbrakk}\ {\isasymLongrightarrow}\ \isavar{ent}\ {\isacharparenleft}{\kern0pt}\isaconst{sds{\isacharunderscore}{\kern0pt}nS}\ \isavar{H}{\isacharparenright}{\kern0pt}\ {\isacharparenleft}{\kern0pt}\isaconst{sds{\isacharunderscore}{\kern0pt}n}\ \isavar{c}{\isacharparenright}{\kern0pt}}%
}%
\SNIP{SIGA-Paper-Statements:thm:sds-langW-0}{%
\isakeywordONE{thm}\isamarkupfalse%
\ sds{\isacharunderscore}{\kern0pt}langW%
\isanewline%
}%
\SNIP{SIGA-Paper-Statements:thm:sds-langW-1}{%
\isa{{\isasymlbrakk}\isaconst{gcalc{\isacharunderscore}{\kern0pt}gfix}\ \isavar{ent}{\isacharsemicolon}{\kern0pt}\ \isaconst{sdt{\isacharunderscore}{\kern0pt}decidedW}\ \isavar{ent}{\isacharsemicolon}{\kern0pt}\ \isaconst{sds{\isacharunderscore}{\kern0pt}valid}\ \isavar{P}{\isacharsemicolon}{\kern0pt}\ \isavar{P}\ {\isasymC}{\isasymlbrakk}\isavar{{\isasymGamma}}\ {\isasymturnstile}\ \isavar{c}{\isasymrbrakk}{\isacharsemicolon}{\kern0pt}\ \isaconst{wfc}\ \isavar{{\isasymGamma}}{\isacharsemicolon}{\kern0pt}\ \isaconst{wft}\ \isavar{c}{\isasymrbrakk}\ {\isasymLongrightarrow}\ \isavar{ent}\ \isavar{{\isasymGamma}}\ \isavar{c}}%
}%
\SNIP{SIGA-Paper-Statements:thm:sds-iga-incl-0}{%
\isakeywordONE{thm}\isamarkupfalse%
\ sds{\isacharunderscore}{\kern0pt}iga{\isacharunderscore}{\kern0pt}incl%
\isanewline%
}%
\SNIP{SIGA-Paper-Statements:thm:sds-iga-incl-1}{%
\isa{{\isasymlbrakk}\isaconst{prf{\isacharunderscore}{\kern0pt}derives{\isachardot}{\kern0pt}entails}\ \isaconst{gi{\isachardot}{\kern0pt}derives}\ \isavar{{\isasymGamma}}\ \isavar{c}{\isacharsemicolon}{\kern0pt}\ \isaconst{sds{\isacharunderscore}{\kern0pt}satS}\ \isavar{{\isasymGamma}}{\isasymrbrakk}\ {\isasymLongrightarrow}\ \isaconst{sds{\isacharunderscore}{\kern0pt}ent}\ \isavar{{\isasymGamma}}\ \isavar{c}}%
}%
\SNIP{SIGA-Paper-Statements:thm:sds-entR-gcalc-gfix-0}{%
\isakeywordONE{thm}\isamarkupfalse%
\ sds{\isacharunderscore}{\kern0pt}entR{\isacharunderscore}{\kern0pt}gcalc{\isacharunderscore}{\kern0pt}gfix%
\isanewline%
}%
\SNIP{SIGA-Paper-Statements:thm:sds-entR-gcalc-gfix-1}{%
\isa{\isaconst{gcalc{\isacharunderscore}{\kern0pt}gfix}\ \isaconst{sds{\isacharunderscore}{\kern0pt}entR}}%
}%
\SNIP{SIGA-Paper-Statements:thm:sds-full-split-0}{%
\isakeywordONE{thm}\isamarkupfalse%
\ sds{\isacharunderscore}{\kern0pt}full{\isacharunderscore}{\kern0pt}split%
\isanewline%
}%
\SNIP{SIGA-Paper-Statements:thm:sds-full-split-1}{%
\isa{\isaconst{sri{\isacharunderscore}{\kern0pt}derives}\ \isavar{P}\ \isavar{{\isasymGamma}}\ \isavar{c}\ {\isasymLongrightarrow}\ \isaconst{sds{\isacharunderscore}{\kern0pt}derivesR}\ \isavar{P}\ \isavar{{\isasymGamma}}\ \isavar{c}\ {\isasymor}\ \isaconst{sds{\isacharunderscore}{\kern0pt}usub}\ \isavar{P}\ \isavar{{\isasymGamma}}\ \isavar{c}}%
}%
\SNIP{SIGA-Paper-Statements:thm:sds-full-list-0}{%
\isakeywordONE{thm}\isamarkupfalse%
\ sds{\isacharunderscore}{\kern0pt}full{\isacharunderscore}{\kern0pt}list%
\isanewline%
}%
\SNIP{SIGA-Paper-Statements:thm:sds-full-list-1}{%
\isa{\isaconst{kS{\isachardot}{\kern0pt}valid}\ \isavar{P}\ {\isasymLongrightarrow}\ \isaconst{sds{\isacharunderscore}{\kern0pt}validR}\ \isavar{P}\ {\isasymor}\ {\isacharparenleft}{\kern0pt}{\isasymexists}\isabound{P{\isadigit{1}}}\ \isabound{H}\ \isabound{d}\ \isabound{P{\isadigit{2}}}{\isachardot}{\kern0pt}\ \isavar{P}\ {\isacharequal}{\kern0pt}\ \isabound{P{\isadigit{1}}}\ {\isacharat}{\kern0pt}\ {\isacharparenleft}{\kern0pt}\isabound{H}{\isacharcomma}{\kern0pt}\ \isabound{d}{\isacharparenright}{\kern0pt}\ {\isacharhash}{\kern0pt}\ \isabound{P{\isadigit{2}}}\ {\isasymand}\ \isaconst{sds{\isacharunderscore}{\kern0pt}usub}\ \isabound{P{\isadigit{2}}}\ \isabound{H}\ \isabound{d}\ {\isasymand}\ {\isasymnot}\ \isaconst{sds{\isacharunderscore}{\kern0pt}derivesR}\ \isabound{P{\isadigit{2}}}\ \isabound{H}\ \isabound{d}{\isacharparenright}{\kern0pt}}%
}%
\SNIP{SIGA-Paper-Statements:thm:sds-valid-of-R-0}{%
\isakeywordONE{thm}\isamarkupfalse%
\ sds{\isacharunderscore}{\kern0pt}valid{\isacharunderscore}{\kern0pt}of{\isacharunderscore}{\kern0pt}R%
\isanewline%
}%
\SNIP{SIGA-Paper-Statements:thm:sds-valid-of-R-1}{%
\isa{{\isasymlbrakk}\isaconst{sds{\isacharunderscore}{\kern0pt}validR}\ \isavar{P}{\isacharsemicolon}{\kern0pt}\ {\isasymforall}\isabound{{\isasymGamma}}\ \isabound{c}{\isachardot}{\kern0pt}\ \isavar{P}\ {\isasymC}{\isasymlbrakk}\isabound{{\isasymGamma}}\ {\isasymturnstile}\ \isabound{c}{\isasymrbrakk}\ {\isasymlongrightarrow}\ \isaconst{sds{\isacharunderscore}{\kern0pt}satS}\ \isabound{{\isasymGamma}}\ {\isasymand}\ \isaconst{sds{\isacharunderscore}{\kern0pt}sat}\ \isabound{c}{\isasymrbrakk}\ {\isasymLongrightarrow}\ \isaconst{sds{\isacharunderscore}{\kern0pt}valid}\ \isavar{P}}%
}%
\SNIP{SIGA-Paper-Statements:thm:sds-localizeW-0}{%
\isakeywordONE{thm}\isamarkupfalse%
\ sds{\isacharunderscore}{\kern0pt}localizeW%
\isanewline%
}%
\SNIP{SIGA-Paper-Statements:thm:sds-localizeW-1}{%
\isa{{\isasymlbrakk}\isaconst{gcalc{\isacharunderscore}{\kern0pt}gfix}\ \isavar{ent}{\isacharsemicolon}{\kern0pt}\ \isaconst{sdt{\isacharunderscore}{\kern0pt}decidedW}\ \isavar{ent}{\isacharsemicolon}{\kern0pt}\ \isaconst{kS{\isachardot}{\kern0pt}valid}\ \isavar{P}{\isacharsemicolon}{\kern0pt}\ \isavar{P}\ {\isasymC}{\isasymlbrakk}\isavar{{\isasymGamma}}\ {\isasymturnstile}\ \isavar{c}{\isasymrbrakk}{\isacharsemicolon}{\kern0pt}\ \isaconst{wfc}\ \isavar{{\isasymGamma}}{\isacharsemicolon}{\kern0pt}\ \isaconst{wft}\ \isavar{c}{\isacharsemicolon}{\kern0pt}\ {\isasymnot}\ \isavar{ent}\ \isavar{{\isasymGamma}}\ \isavar{c}{\isasymrbrakk}\ {\isasymLongrightarrow}\ {\isacharparenleft}{\kern0pt}{\isasymexists}\isabound{{\isasymGamma}{\isacharprime}{\kern0pt}}\ \isabound{c{\isacharprime}{\kern0pt}}{\isachardot}{\kern0pt}\ \isavar{P}\ {\isasymC}{\isasymlbrakk}\isabound{{\isasymGamma}{\isacharprime}{\kern0pt}}\ {\isasymturnstile}\ \isabound{c{\isacharprime}{\kern0pt}}{\isasymrbrakk}\ {\isasymand}\ {\isacharparenleft}{\kern0pt}{\isasymnot}\ \isaconst{sds{\isacharunderscore}{\kern0pt}satS}\ \isabound{{\isasymGamma}{\isacharprime}{\kern0pt}}\ {\isasymor}\ {\isasymnot}\ \isaconst{sds{\isacharunderscore}{\kern0pt}sat}\ \isabound{c{\isacharprime}{\kern0pt}}{\isacharparenright}{\kern0pt}{\isacharparenright}{\kern0pt}\ {\isasymor}\ {\isacharparenleft}{\kern0pt}{\isasymexists}\isabound{P{\isadigit{1}}}\ \isabound{H}\ \isabound{d}\ \isabound{P{\isadigit{2}}}{\isachardot}{\kern0pt}\ \isavar{P}\ {\isacharequal}{\kern0pt}\ \isabound{P{\isadigit{1}}}\ {\isacharat}{\kern0pt}\ {\isacharparenleft}{\kern0pt}\isabound{H}{\isacharcomma}{\kern0pt}\ \isabound{d}{\isacharparenright}{\kern0pt}\ {\isacharhash}{\kern0pt}\ \isabound{P{\isadigit{2}}}\ {\isasymand}\ \isaconst{sds{\isacharunderscore}{\kern0pt}usub}\ \isabound{P{\isadigit{2}}}\ \isabound{H}\ \isabound{d}\ {\isasymand}\ {\isasymnot}\ \isaconst{sds{\isacharunderscore}{\kern0pt}derivesR}\ \isabound{P{\isadigit{2}}}\ \isabound{H}\ \isabound{d}{\isacharparenright}{\kern0pt}}%
}%
\SNIP{SIGA-Paper-Statements:context:sds-pex-0}{%
\isakeywordONE{context}\isamarkupfalse%
\ sds{\isacharunderscore}{\kern0pt}pex%
}%
\SNIP{SIGA-Paper-Statements:thm:sds-pex-ctl-0}{%
\isakeywordONE{thm}\isamarkupfalse%
\ sds{\isacharunderscore}{\kern0pt}pex{\isacharunderscore}{\kern0pt}ctl%
\isanewline%
}%
\SNIP{SIGA-Paper-Statements:thm:sds-pex-ctl-1}{%
\isa{{\isasymexists}\isabound{P}{\isachardot}{\kern0pt}\ \isaconst{sds{\isacharunderscore}{\kern0pt}valid}\ {\isacharparenleft}{\kern0pt}{\isacharparenleft}{\kern0pt}{\isacharbraceleft}{\kern0pt}{\isacharbar}{\kern0pt}{\isacharbar}{\kern0pt}{\isacharbraceright}{\kern0pt}{\isacharcomma}{\kern0pt}\ \isactrlbold {\isasymnot}\isactrlbold {\isadigit{0}}\ \isactrlbold {\isacharequal}{\kern0pt}\ \isactrlbold S\ \isactrlbold {\isadigit{0}}{\isacharparenright}{\kern0pt}\ {\isacharhash}{\kern0pt}\ \isabound{P}{\isacharparenright}{\kern0pt}\ {\isasymand}\ \isabound{P}\ {\isasymC}{\isasymlbrakk}{\isacharbraceleft}{\kern0pt}{\isacharbar}{\kern0pt}{\isacharbar}{\kern0pt}{\isacharbraceright}{\kern0pt}\ {\isasymturnstile}\ \isaconst{sgf{\isacharunderscore}{\kern0pt}accW}\ \isactrlbold {\isasymcdot}\ \isactrlbold {\isadigit{0}}{\isasymrbrakk}\ {\isasymand}\ \isabound{P}\ {\isasymC}{\isasymlbrakk}{\isacharbraceleft}{\kern0pt}{\isacharbar}{\kern0pt}\isactrlbold v\isactrlsub {\isadigit{0}}\ \isactrlbold N{\isacharcomma}{\kern0pt}\ \isaconst{bsub}\ \isactrlbold v\isactrlsub {\isadigit{0}}\ {\isacharparenleft}{\kern0pt}\isaconst{sgf{\isacharunderscore}{\kern0pt}asub}\ {\isacharparenleft}{\kern0pt}\isactrlbold {\isasymlambda}\isaconst{sgf{\isacharunderscore}{\kern0pt}accC}{\isacharparenright}{\kern0pt}\ \isaconst{sgf{\isacharunderscore}{\kern0pt}accPhi}{\isacharparenright}{\kern0pt}{\isacharbar}{\kern0pt}{\isacharbraceright}{\kern0pt}\ {\isasymturnstile}\ \isaconst{bsub}\ \isactrlbold v\isactrlsub {\isadigit{0}}\ \isaconst{sgf{\isacharunderscore}{\kern0pt}accC}{\isasymrbrakk}\ {\isasymand}\ \isabound{P}\ {\isasymC}{\isasymlbrakk}{\isacharbraceleft}{\kern0pt}{\isacharbar}{\kern0pt}{\isacharbar}{\kern0pt}{\isacharbraceright}{\kern0pt}\ {\isasymturnstile}\ \isactrlbold {\isadigit{0}}\ \isactrlbold N{\isasymrbrakk}\ {\isasymand}\ \isaconst{sgf{\isacharunderscore}{\kern0pt}gfix}\ \isabound{P}\ {\isacharbraceleft}{\kern0pt}{\isacharbar}{\kern0pt}{\isacharbar}{\kern0pt}{\isacharbraceright}{\kern0pt}\ {\isacharparenleft}{\kern0pt}\isactrlbold {\isasymnot}\isactrlbold {\isadigit{0}}\ \isactrlbold {\isacharequal}{\kern0pt}\ \isactrlbold S\ \isactrlbold {\isadigit{0}}{\isacharparenright}{\kern0pt}}%
}%
\SNIP{SIGA-Paper-Statements:context:c3-exG+2-0}{%
\isakeywordONE{context}\isamarkupfalse%
\ c{\isadigit{3}}{\isacharunderscore}{\kern0pt}exG%
}%
\SNIP{SIGA-Paper-Statements:thm:c3-fold-0}{%
\isakeywordONE{thm}\isamarkupfalse%
\ c{\isadigit{3}}{\isacharunderscore}{\kern0pt}fold%
\isanewline%
}%
\SNIP{SIGA-Paper-Statements:thm:c3-fold-1}{%
\isa{{\isasymlbrakk}\isaconst{c{\isadigit{3}}Snd}\ \isavar{Dt}\ \isavar{Dt}{\isacharsemicolon}{\kern0pt}\ \isaconst{wfcW}\ {\isacharparenleft}{\kern0pt}\isaconst{wftx}\ \isafree{E}{\isacharparenright}{\kern0pt}\ \isavar{{\isasymGamma}}{\isacharsemicolon}{\kern0pt}\ \isavar{{\isasymGamma}}\ {\isasymVdash}\ \isavar{x}\ \isactrlbold N{\isasymrbrakk}\ {\isasymLongrightarrow}\ \isavar{{\isasymGamma}}\ {\isasymturnstile}\ \isaconst{cmp}\ {\isacharparenleft}{\kern0pt}\isaconst{validChkD}\ \isavar{Dt}{\isacharparenright}{\kern0pt}\ \isactrlbold {\isasymcdot}\ \isavar{x}\ \isactrlbold {\isasymcdot}\ \isavar{x}\ \isactrlbold {\isacharequal}{\kern0pt}\ \isactrlbold n\isaconst{Suc}\ {\isadigit{0}}\ \isactrlbold {\isasymlongrightarrow}\ \isaconst{c{\isadigit{3}}AllT}\ \isavar{x}}%
}%
\SNIP{SIGA-Paper-Statements:thm:c3-ConIGA-of-fold-0}{%
\isakeywordONE{thm}\isamarkupfalse%
\ c{\isadigit{3}}{\isacharunderscore}{\kern0pt}ConIGA{\isacharunderscore}{\kern0pt}of{\isacharunderscore}{\kern0pt}fold%
\isanewline%
}%
\SNIP{SIGA-Paper-Statements:thm:c3-ConIGA-of-fold-1}{%
\isa{\isaconst{c{\isadigit{3}}Snd}\ {\isacharparenleft}{\kern0pt}\isaconst{drvChkIdxG}\ {\isacharparenleft}{\kern0pt}\isaconst{drvChkList}\ {\isacharat}{\kern0pt}\ {\isacharbrackleft}{\kern0pt}\isaconst{chkGfixIdx}{\isacharbrackright}{\kern0pt}{\isacharparenright}{\kern0pt}{\isacharparenright}{\kern0pt}\ {\isacharparenleft}{\kern0pt}\isaconst{drvChkIdxG}\ {\isacharparenleft}{\kern0pt}\isaconst{drvChkList}\ {\isacharat}{\kern0pt}\ {\isacharbrackleft}{\kern0pt}\isaconst{chkGfixIdx}{\isacharbrackright}{\kern0pt}{\isacharparenright}{\kern0pt}{\isacharparenright}{\kern0pt}\ {\isasymLongrightarrow}\ {\isasymemptyset}\ {\isasymturnstile}\ \isaconst{ConIGA}}%
}%
\SNIP{SIGA-Paper-Statements:thm:c3-snd-table-0}{%
\isakeywordONE{thm}\isamarkupfalse%
\ c{\isadigit{3}}{\isacharunderscore}{\kern0pt}snd{\isacharunderscore}{\kern0pt}table%
\isanewline%
}%
\SNIP{SIGA-Paper-Statements:thm:c3-snd-table-1}{%
\isa{\isaconst{c{\isadigit{3}}Snd}\ {\isacharparenleft}{\kern0pt}\isaconst{drvChkIdxG}\ {\isacharparenleft}{\kern0pt}\isaconst{drvChkList}\ {\isacharat}{\kern0pt}\ {\isacharbrackleft}{\kern0pt}\isaconst{chkGfixIdx}{\isacharbrackright}{\kern0pt}{\isacharparenright}{\kern0pt}{\isacharparenright}{\kern0pt}\ {\isacharparenleft}{\kern0pt}\isaconst{drvChkIdxG}\ {\isacharparenleft}{\kern0pt}\isaconst{drvChkList}\ {\isacharat}{\kern0pt}\ {\isacharbrackleft}{\kern0pt}\isaconst{chkGfixIdx}{\isacharbrackright}{\kern0pt}{\isacharparenright}{\kern0pt}{\isacharparenright}{\kern0pt}}%
}%
\SNIP{SIGA-Paper-Statements:thm:c3-nest-0}{%
\isakeywordONE{thm}\isamarkupfalse%
\ c{\isadigit{3}}{\isacharunderscore}{\kern0pt}nest%
\isanewline%
}%
\SNIP{SIGA-Paper-Statements:thm:c3-nest-1}{%
\isa{{\isacharparenleft}{\kern0pt}{\isasymAnd}\isabound{E}{\isachardot}{\kern0pt}\ \isabound{E}\ {\isasymin}\ \isaconst{set}\ \isavar{Es}\ {\isasymLongrightarrow}\ \isaconst{c{\isadigit{3}}Snd}\ \isavar{Dt}\ \isabound{E}{\isacharparenright}{\kern0pt}\ {\isasymLongrightarrow}\ \isaconst{c{\isadigit{3}}Snd}\ \isavar{Dt}\ {\isacharparenleft}{\kern0pt}\isaconst{orNestIdx}\ \isavar{Es}{\isacharparenright}{\kern0pt}}%
}%
\SNIP{SIGA-Paper-Statements:thm:c3-nd-root-0}{%
\isakeywordONE{thm}\isamarkupfalse%
\ c{\isadigit{3}}{\isacharunderscore}{\kern0pt}nd{\isacharunderscore}{\kern0pt}root%
\isanewline%
}%
\SNIP{SIGA-Paper-Statements:thm:c3-nd-root-1}{%
\isa{{\isasymlbrakk}\isaconst{wfcW}\ {\isacharparenleft}{\kern0pt}\isaconst{wftx}\ \isafree{E}{\isacharparenright}{\kern0pt}\ \isavar{{\isasymGamma}}{\isacharsemicolon}{\kern0pt}\ \isavar{{\isasymGamma}}\ {\isasymturnstile}\ \isavar{j}\ \isactrlbold N{\isacharsemicolon}{\kern0pt}\ \isaconst{wft}\ \isavar{j}{\isacharsemicolon}{\kern0pt}\ \isavar{{\isasymGamma}}\ {\isasymturnstile}\ \isaconst{cmp}\ \isaconst{length{\isacharunderscore}{\kern0pt}encIdx}\ \isactrlbold {\isasymcdot}\ \isaconst{cpFst}\ \isavar{j}\ \isactrlbold {\isasymcdot}\ \isaconst{cpFst}\ \isavar{j}\ \isactrlbold {\isacharequal}{\kern0pt}\ \isactrlbold {\isadigit{0}}{\isacharsemicolon}{\kern0pt}\ \isavar{{\isasymGamma}}\ {\isasymturnstile}\ \isaconst{cmp}\ \isaconst{clScIdx}\ \isactrlbold {\isasymcdot}\ \isactrlbold {\isadigit{0}}\ \isactrlbold {\isasymcdot}\ \isaconst{cpSnd}\ \isavar{j}\ \isactrlbold {\isasymnoteq}\ \isactrlbold {\isadigit{0}}{\isacharsemicolon}{\kern0pt}\ \isavar{{\isasymGamma}}\ {\isasymturnstile}\ \isaconst{c{\isadigit{3}}NdG}\ \isavar{j}\ {\isacharparenleft}{\kern0pt}\isactrlbold S\ \isavar{j}{\isacharparenright}{\kern0pt}{\isasymrbrakk}\ {\isasymLongrightarrow}\ \isavar{{\isasymGamma}}\ {\isasymturnstile}\ \isaconst{tV}\ \isaconst{trmTr}\ {\isacharparenleft}{\kern0pt}\isaconst{iSubM}\ \isactrlbold {\isadigit{0}}\ {\isacharparenleft}{\kern0pt}\isaconst{cpSnd}\ \isavar{j}{\isacharparenright}{\kern0pt}{\isacharparenright}{\kern0pt}\ {\isacharparenleft}{\kern0pt}\isactrlbold n\isaconst{Suc}\ {\isadigit{0}}{\isacharparenright}{\kern0pt}}%
}%
\SNIP{SIGA-Paper-Statements:thm:c3-root-step-0}{%
\isakeywordONE{thm}\isamarkupfalse%
\ c{\isadigit{3}}{\isacharunderscore}{\kern0pt}root{\isacharunderscore}{\kern0pt}step%
\isanewline%
}%
\SNIP{SIGA-Paper-Statements:thm:c3-root-step-1}{%
\isa{{\isasymlbrakk}\isaconst{wfcW}\ {\isacharparenleft}{\kern0pt}\isaconst{wftx}\ \isafree{E}{\isacharparenright}{\kern0pt}\ \isavar{{\isasymTheta}}{\isacharsemicolon}{\kern0pt}\ \isavar{{\isasymTheta}}\ {\isasymturnstile}\ \isavar{j}\ \isactrlbold N{\isacharsemicolon}{\kern0pt}\ \isavar{{\isasymTheta}}\ {\isasymturnstile}\ \isavar{m}\ \isactrlbold N{\isacharsemicolon}{\kern0pt}\ \isavar{{\isasymTheta}}\ {\isasymturnstile}\ \isaconst{cmp}\ \isaconst{length{\isacharunderscore}{\kern0pt}encIdx}\ \isactrlbold {\isasymcdot}\ \isaconst{cpFst}\ \isavar{j}\ \isactrlbold {\isasymcdot}\ \isaconst{cpFst}\ \isavar{j}\ \isactrlbold {\isacharequal}{\kern0pt}\ \isactrlbold {\isadigit{0}}{\isacharsemicolon}{\kern0pt}\ \isavar{{\isasymTheta}}\ {\isasymturnstile}\ \isaconst{cmp}\ \isaconst{clScIdx}\ \isactrlbold {\isasymcdot}\ \isactrlbold {\isadigit{0}}\ \isactrlbold {\isasymcdot}\ \isaconst{cpSnd}\ \isavar{j}\ \isactrlbold {\isasymnoteq}\ \isactrlbold {\isadigit{0}}{\isacharsemicolon}{\kern0pt}\ \isavar{{\isasymTheta}}\ {\isasymturnstile}\ \isaconst{c{\isadigit{3}}NdG}\ \isavar{j}\ {\isacharparenleft}{\kern0pt}\isactrlbold S\ \isavar{m}{\isacharparenright}{\kern0pt}{\isacharsemicolon}{\kern0pt}\ \isaconst{wft}\ \isavar{j}{\isacharsemicolon}{\kern0pt}\ \isaconst{wft}\ \isavar{m}{\isasymrbrakk}\ {\isasymLongrightarrow}\ \isavar{{\isasymTheta}}\ {\isasymturnstile}\ \isaconst{c{\isadigit{3}}NdG}\ \isavar{j}\ \isavar{m}}%
}%
\SNIP{SIGA-Paper-Statements:thm:c3-nd-intro-0}{%
\isakeywordONE{thm}\isamarkupfalse%
\ c{\isadigit{3}}{\isacharunderscore}{\kern0pt}nd{\isacharunderscore}{\kern0pt}intro%
\isanewline%
}%
\SNIP{SIGA-Paper-Statements:thm:c3-nd-intro-1}{%
\isa{{\isasymlbrakk}\isaconst{wfcW}\ {\isacharparenleft}{\kern0pt}\isaconst{wftx}\ \isafree{E}{\isacharparenright}{\kern0pt}\ \isavar{{\isasymGamma}}{\isacharsemicolon}{\kern0pt}\ \isavar{{\isasymGamma}}\ {\isasymturnstile}\ \isavar{j}\ \isactrlbold N{\isacharsemicolon}{\kern0pt}\ \isavar{{\isasymGamma}}\ {\isasymturnstile}\ \isavar{B}\ \isactrlbold N{\isacharsemicolon}{\kern0pt}\ \isaconst{wft}\ \isavar{j}{\isacharsemicolon}{\kern0pt}\ \isaconst{wft}\ \isavar{B}{\isacharsemicolon}{\kern0pt}\ {\isasymAnd}\isabound{{\isasymTheta}}\ \isabound{z}{\isachardot}{\kern0pt}\ {\isasymlbrakk}\isaconst{wfcW}\ {\isacharparenleft}{\kern0pt}\isaconst{wftx}\ \isafree{E}{\isacharparenright}{\kern0pt}\ \isabound{{\isasymTheta}}{\isacharsemicolon}{\kern0pt}\ {\isasymAnd}\isabound{{\isasymphi}}{\isachardot}{\kern0pt}\ \isavar{{\isasymGamma}}\ {\isasymturnstile}\ \isabound{{\isasymphi}}\ {\isasymLongrightarrow}\ \isabound{{\isasymTheta}}\ {\isasymturnstile}\ \isabound{{\isasymphi}}{\isacharsemicolon}{\kern0pt}\ \isaconst{wft}\ \isabound{z}{\isacharsemicolon}{\kern0pt}\ \isabound{{\isasymTheta}}\ {\isasymturnstile}\ \isabound{z}\ \isactrlbold N{\isacharsemicolon}{\kern0pt}\ \isabound{{\isasymTheta}}\ {\isasymturnstile}\ \isaconst{fkiGz}\ \isactrlbold {\isasymcdot}\ \isabound{z}{\isacharsemicolon}{\kern0pt}\ \isabound{{\isasymTheta}}\ {\isasymturnstile}\ \isaconst{cmp}\ \isaconst{allClIdx}\ \isactrlbold {\isasymcdot}\ \isabound{z}\ \isactrlbold {\isasymcdot}\ \isavar{B}\ \isactrlbold {\isasymnoteq}\ \isactrlbold {\isadigit{0}}{\isacharsemicolon}{\kern0pt}\ \isabound{{\isasymTheta}}\ {\isasymturnstile}\ \isaconst{HypT}\ \isaconst{trmTr}\ \isabound{z}\ {\isacharparenleft}{\kern0pt}\isaconst{cpFst}\ \isavar{j}{\isacharparenright}{\kern0pt}{\isasymrbrakk}\ {\isasymLongrightarrow}\ \isabound{{\isasymTheta}}\ {\isasymturnstile}\ \isaconst{tV}\ \isaconst{trmTr}\ {\isacharparenleft}{\kern0pt}\isaconst{iSubM}\ \isabound{z}\ {\isacharparenleft}{\kern0pt}\isaconst{cpSnd}\ \isavar{j}{\isacharparenright}{\kern0pt}{\isacharparenright}{\kern0pt}\ {\isacharparenleft}{\kern0pt}\isactrlbold n\isaconst{Suc}\ {\isadigit{0}}{\isacharparenright}{\kern0pt}{\isasymrbrakk}\ {\isasymLongrightarrow}\ \isavar{{\isasymGamma}}\ {\isasymturnstile}\ \isaconst{c{\isadigit{3}}NdG}\ \isavar{j}\ \isavar{B}}%
}%
\SNIP{SIGA-Paper-Statements:thm:c3-nd-use-0}{%
\isakeywordONE{thm}\isamarkupfalse%
\ c{\isadigit{3}}{\isacharunderscore}{\kern0pt}nd{\isacharunderscore}{\kern0pt}use%
\isanewline%
}%
\SNIP{SIGA-Paper-Statements:thm:c3-nd-use-1}{%
\isa{{\isasymlbrakk}\isavar{{\isasymGamma}}\ {\isasymturnstile}\ \isaconst{c{\isadigit{3}}NdG}\ \isavar{j}\ \isavar{B}{\isacharsemicolon}{\kern0pt}\ \isavar{{\isasymGamma}}\ {\isasymturnstile}\ \isavar{z}\ \isactrlbold N{\isacharsemicolon}{\kern0pt}\ \isavar{{\isasymGamma}}\ {\isasymturnstile}\ \isavar{j}\ \isactrlbold N{\isacharsemicolon}{\kern0pt}\ \isaconst{wft}\ \isavar{z}{\isacharsemicolon}{\kern0pt}\ \isaconst{wft}\ \isavar{j}{\isacharsemicolon}{\kern0pt}\ \isaconst{wft}\ \isavar{B}{\isacharsemicolon}{\kern0pt}\ \isavar{{\isasymGamma}}\ {\isasymturnstile}\ \isaconst{fkiGz}\ \isactrlbold {\isasymcdot}\ \isavar{z}{\isacharsemicolon}{\kern0pt}\ \isavar{{\isasymGamma}}\ {\isasymturnstile}\ \isaconst{cmp}\ \isaconst{allClIdx}\ \isactrlbold {\isasymcdot}\ \isavar{z}\ \isactrlbold {\isasymcdot}\ \isavar{B}\ \isactrlbold {\isasymnoteq}\ \isactrlbold {\isadigit{0}}{\isacharsemicolon}{\kern0pt}\ \isavar{{\isasymGamma}}\ {\isasymturnstile}\ \isaconst{HypT}\ \isaconst{trmTr}\ \isavar{z}\ {\isacharparenleft}{\kern0pt}\isaconst{cpFst}\ \isavar{j}{\isacharparenright}{\kern0pt}{\isasymrbrakk}\ {\isasymLongrightarrow}\ \isavar{{\isasymGamma}}\ {\isasymturnstile}\ \isaconst{tV}\ \isaconst{trmTr}\ {\isacharparenleft}{\kern0pt}\isaconst{iSubM}\ \isavar{z}\ {\isacharparenleft}{\kern0pt}\isaconst{cpSnd}\ \isavar{j}{\isacharparenright}{\kern0pt}{\isacharparenright}{\kern0pt}\ {\isacharparenleft}{\kern0pt}\isactrlbold n\isaconst{Suc}\ {\isadigit{0}}{\isacharparenright}{\kern0pt}}%
}%
\SNIP{SIGA-Paper-Statements:thm:c3-nd-cite-0}{%
\isakeywordONE{thm}\isamarkupfalse%
\ c{\isadigit{3}}{\isacharunderscore}{\kern0pt}nd{\isacharunderscore}{\kern0pt}cite%
\isanewline%
}%
\SNIP{SIGA-Paper-Statements:thm:c3-nd-cite-1}{%
\isa{{\isasymlbrakk}\isavar{{\isasymGamma}}\ {\isasymturnstile}\ \isaconst{c{\isadigit{3}}AllT}\ \isavar{t}{\isacharsemicolon}{\kern0pt}\ \isavar{{\isasymGamma}}\ {\isasymturnstile}\ \isavar{t}\ \isactrlbold N{\isacharsemicolon}{\kern0pt}\ \isavar{{\isasymGamma}}\ {\isasymturnstile}\ \isavar{m}\ \isactrlbold N{\isacharsemicolon}{\kern0pt}\ \isavar{{\isasymGamma}}\ {\isasymturnstile}\ \isaconst{gapSub}\ {\isacharparenleft}{\kern0pt}\isactrlbold S\ \isavar{m}{\isacharparenright}{\kern0pt}\ {\isacharparenleft}{\kern0pt}\isaconst{cmp}\ \isaconst{length{\isacharunderscore}{\kern0pt}encIdx}\ \isactrlbold {\isasymcdot}\ \isavar{t}\ \isactrlbold {\isasymcdot}\ \isavar{t}{\isacharparenright}{\kern0pt}\ \isactrlbold {\isacharequal}{\kern0pt}\ \isactrlbold {\isadigit{0}}{\isacharsemicolon}{\kern0pt}\ \isavar{{\isasymGamma}}\ {\isasymturnstile}\ \isaconst{cpFst}\ {\isacharparenleft}{\kern0pt}\isaconst{trmPredR}\ {\isacharparenleft}{\kern0pt}\isaconst{cmp}\ \isaconst{opt{\isacharunderscore}{\kern0pt}hd{\isacharunderscore}{\kern0pt}encIdx}\ \isactrlbold {\isasymcdot}\ \isaconst{lstDrop}\ \isavar{t}\ \isavar{m}\ \isactrlbold {\isasymcdot}\ \isaconst{lstDrop}\ \isavar{t}\ \isavar{m}{\isacharparenright}{\kern0pt}{\isacharparenright}{\kern0pt}\ \isactrlbold {\isacharequal}{\kern0pt}\ \isavar{H}{\isacharsemicolon}{\kern0pt}\ \isavar{{\isasymGamma}}\ {\isasymturnstile}\ \isavar{z}\ \isactrlbold N{\isacharsemicolon}{\kern0pt}\ \isavar{{\isasymGamma}}\ {\isasymturnstile}\ \isaconst{fkiGz}\ \isactrlbold {\isasymcdot}\ \isavar{z}{\isacharsemicolon}{\kern0pt}\ \isavar{{\isasymGamma}}\ {\isasymturnstile}\ \isaconst{cmp}\ \isaconst{allClIdx}\ \isactrlbold {\isasymcdot}\ \isavar{z}\ \isactrlbold {\isasymcdot}\ {\isacharparenleft}{\kern0pt}\isactrlbold S\ \isaconst{trmPredR}\ {\isacharparenleft}{\kern0pt}\isaconst{cmp}\ \isaconst{opt{\isacharunderscore}{\kern0pt}hd{\isacharunderscore}{\kern0pt}encIdx}\ \isactrlbold {\isasymcdot}\ \isaconst{lstDrop}\ \isavar{t}\ \isavar{m}\ \isactrlbold {\isasymcdot}\ \isaconst{lstDrop}\ \isavar{t}\ \isavar{m}{\isacharparenright}{\kern0pt}{\isacharparenright}{\kern0pt}\ \isactrlbold {\isasymnoteq}\ \isactrlbold {\isadigit{0}}{\isacharsemicolon}{\kern0pt}\ \isavar{{\isasymGamma}}\ {\isasymturnstile}\ \isaconst{HypT}\ \isaconst{trmTr}\ \isavar{z}\ \isavar{H}{\isacharsemicolon}{\kern0pt}\ \isaconst{wft}\ \isavar{t}{\isacharsemicolon}{\kern0pt}\ \isaconst{wft}\ \isavar{m}{\isacharsemicolon}{\kern0pt}\ \isaconst{wft}\ \isavar{z}{\isacharsemicolon}{\kern0pt}\ \isaconst{wft}\ \isavar{H}{\isasymrbrakk}\ {\isasymLongrightarrow}\ \isavar{{\isasymGamma}}\ {\isasymturnstile}\ \isaconst{tV}\ \isaconst{trmTr}\ {\isacharparenleft}{\kern0pt}\isaconst{iSubM}\ \isavar{z}\ {\isacharparenleft}{\kern0pt}\isaconst{cpSnd}\ {\isacharparenleft}{\kern0pt}\isaconst{trmPredR}\ {\isacharparenleft}{\kern0pt}\isaconst{cmp}\ \isaconst{opt{\isacharunderscore}{\kern0pt}hd{\isacharunderscore}{\kern0pt}encIdx}\ \isactrlbold {\isasymcdot}\ \isaconst{lstDrop}\ \isavar{t}\ \isavar{m}\ \isactrlbold {\isasymcdot}\ \isaconst{lstDrop}\ \isavar{t}\ \isavar{m}{\isacharparenright}{\kern0pt}{\isacharparenright}{\kern0pt}{\isacharparenright}{\kern0pt}{\isacharparenright}{\kern0pt}\ {\isacharparenleft}{\kern0pt}\isactrlbold n\isaconst{Suc}\ {\isadigit{0}}{\isacharparenright}{\kern0pt}}%
}%
\SNIP{SIGA-Paper-Statements:thm:c3-det-0}{%
\isakeywordONE{thm}\isamarkupfalse%
\ c{\isadigit{3}}{\isacharunderscore}{\kern0pt}det%
\isanewline%
}%
\SNIP{SIGA-Paper-Statements:thm:c3-det-1}{%
\isa{{\isasymlbrakk}\isavar{{\isasymGamma}}\ {\isasymturnstile}\ \isaconst{trmTr}\ \isactrlbold {\isasymcdot}\ \isavar{j}{\isacharsemicolon}{\kern0pt}\ \isavar{{\isasymGamma}}\ {\isasymturnstile}\ \isavar{j}\ \isactrlbold N{\isacharsemicolon}{\kern0pt}\ \isaconst{wft}\ \isavar{j}{\isasymrbrakk}\ {\isasymLongrightarrow}\ \isavar{{\isasymGamma}}\ {\isasymturnstile}\ \isaconst{bsub}\ \isavar{j}\ \isaconst{trDetM}}%
}%
\SNIP{SIGA-Paper-Statements:thm:c3-D-det-0}{%
\isakeywordONE{thm}\isamarkupfalse%
\ c{\isadigit{3}}{\isacharunderscore}{\kern0pt}D{\isacharunderscore}{\kern0pt}det%
\isanewline%
}%
\SNIP{SIGA-Paper-Statements:thm:c3-D-det-1}{%
\isa{{\isasymlbrakk}\isavar{{\isasymGamma}}\ {\isasymturnstile}\ \isavar{c}\ \isactrlbold N{\isacharsemicolon}{\kern0pt}\ \isavar{{\isasymGamma}}\ {\isasymturnstile}\ \isavar{v}\ \isactrlbold N{\isacharsemicolon}{\kern0pt}\ \isavar{{\isasymGamma}}\ {\isasymturnstile}\ \isavar{w}\ \isactrlbold N{\isacharsemicolon}{\kern0pt}\ \isavar{{\isasymGamma}}\ {\isasymturnstile}\ \isaconst{tV}\ \isaconst{trmTr}\ \isavar{c}\ \isavar{v}{\isacharsemicolon}{\kern0pt}\ \isavar{{\isasymGamma}}\ {\isasymturnstile}\ \isaconst{tV}\ \isaconst{trmTr}\ \isavar{c}\ \isavar{w}{\isacharsemicolon}{\kern0pt}\ \isaconst{wft}\ \isavar{c}{\isacharsemicolon}{\kern0pt}\ \isaconst{wft}\ \isavar{v}{\isacharsemicolon}{\kern0pt}\ \isaconst{wft}\ \isavar{w}{\isasymrbrakk}\ {\isasymLongrightarrow}\ \isavar{{\isasymGamma}}\ {\isasymturnstile}\ \isavar{w}\ \isactrlbold {\isacharequal}{\kern0pt}\ \isavar{v}}%
}%
\SNIP{SIGA-Paper-Statements:thm:c3-H-fwd-0}{%
\isakeywordONE{thm}\isamarkupfalse%
\ c{\isadigit{3}}{\isacharunderscore}{\kern0pt}H{\isacharunderscore}{\kern0pt}fwd%
\isanewline%
}%
\SNIP{SIGA-Paper-Statements:thm:c3-H-fwd-1}{%
\isa{{\isasymlbrakk}\isavar{{\isasymGamma}}\ {\isasymturnstile}\ \isavar{c}\ \isactrlbold N{\isacharsemicolon}{\kern0pt}\ \isavar{{\isasymGamma}}\ {\isasymturnstile}\ \isavar{c{\isacharprime}{\kern0pt}}\ \isactrlbold N{\isacharsemicolon}{\kern0pt}\ \isavar{{\isasymGamma}}\ {\isasymturnstile}\ \isavar{r}\ \isactrlbold N{\isacharsemicolon}{\kern0pt}\ \isavar{{\isasymGamma}}\ {\isasymturnstile}\ \isaconst{cpFst}\ {\isacharparenleft}{\kern0pt}\isaconst{trmPredR}\ {\isacharparenleft}{\kern0pt}\isaconst{cmp}\ \isaconst{headRedXIdx}\ \isactrlbold {\isasymcdot}\ \isactrlbold {\isadigit{0}}\ \isactrlbold {\isasymcdot}\ \isaconst{cpPair}\ \isactrlbold {\isadigit{0}}\ \isavar{c}{\isacharparenright}{\kern0pt}{\isacharparenright}{\kern0pt}\ \isactrlbold {\isacharequal}{\kern0pt}\ \isactrlbold S\ \isavar{c{\isacharprime}{\kern0pt}}{\isacharsemicolon}{\kern0pt}\ \isavar{{\isasymGamma}}\ {\isasymturnstile}\ \isaconst{tV}\ \isaconst{trmTr}\ \isavar{c}\ \isavar{r}{\isacharsemicolon}{\kern0pt}\ \isaconst{wft}\ \isavar{c}{\isacharsemicolon}{\kern0pt}\ \isaconst{wft}\ \isavar{c{\isacharprime}{\kern0pt}}{\isacharsemicolon}{\kern0pt}\ \isaconst{wft}\ \isavar{r}{\isasymrbrakk}\ {\isasymLongrightarrow}\ \isavar{{\isasymGamma}}\ {\isasymturnstile}\ \isaconst{tV}\ \isaconst{trmTr}\ \isavar{c{\isacharprime}{\kern0pt}}\ \isavar{r}}%
}%
\SNIP{SIGA-Paper-Statements:thm:c3-H-bwd-0}{%
\isakeywordONE{thm}\isamarkupfalse%
\ c{\isadigit{3}}{\isacharunderscore}{\kern0pt}H{\isacharunderscore}{\kern0pt}bwd%
\isanewline%
}%
\SNIP{SIGA-Paper-Statements:thm:c3-H-bwd-1}{%
\isa{{\isasymlbrakk}\isaconst{wfcW}\ {\isacharparenleft}{\kern0pt}\isaconst{wftx}\ \isafree{E}{\isacharparenright}{\kern0pt}\ \isavar{{\isasymGamma}}{\isacharsemicolon}{\kern0pt}\ \isavar{{\isasymGamma}}\ {\isasymVdash}\ \isavar{c}\ \isactrlbold N{\isacharsemicolon}{\kern0pt}\ \isavar{{\isasymGamma}}\ {\isasymVdash}\ \isavar{c{\isacharprime}{\kern0pt}}\ \isactrlbold N{\isacharsemicolon}{\kern0pt}\ \isavar{{\isasymGamma}}\ {\isasymVdash}\ \isavar{r}\ \isactrlbold N{\isacharsemicolon}{\kern0pt}\ \isavar{{\isasymGamma}}\ {\isasymturnstile}\ \isaconst{iIsCode}\ \isavar{c}\ \isactrlbold {\isasymnoteq}\ \isactrlbold {\isadigit{0}}{\isacharsemicolon}{\kern0pt}\ \isavar{{\isasymGamma}}\ {\isasymturnstile}\ \isaconst{cpFst}\ {\isacharparenleft}{\kern0pt}\isaconst{trmPredR}\ {\isacharparenleft}{\kern0pt}\isaconst{cmp}\ \isaconst{headRedXIdx}\ \isactrlbold {\isasymcdot}\ \isactrlbold {\isadigit{0}}\ \isactrlbold {\isasymcdot}\ \isaconst{cpPair}\ \isactrlbold {\isadigit{0}}\ \isavar{c}{\isacharparenright}{\kern0pt}{\isacharparenright}{\kern0pt}\ \isactrlbold {\isacharequal}{\kern0pt}\ \isactrlbold S\ \isavar{c{\isacharprime}{\kern0pt}}{\isacharsemicolon}{\kern0pt}\ \isavar{{\isasymGamma}}\ {\isasymturnstile}\ \isaconst{trmTr}\ \isactrlbold {\isasymcdot}\ \isaconst{trP}\ \isactrlbold {\isadigit{0}}\ \isavar{c{\isacharprime}{\kern0pt}}\ \isavar{r}{\isasymrbrakk}\ {\isasymLongrightarrow}\ \isavar{{\isasymGamma}}\ {\isasymturnstile}\ \isaconst{trmTr}\ \isactrlbold {\isasymcdot}\ \isaconst{trP}\ \isactrlbold {\isadigit{0}}\ \isavar{c}\ \isavar{r}}%
}%
\SNIP{SIGA-Paper-Statements:thm:c3-hb-all-0}{%
\isakeywordONE{thm}\isamarkupfalse%
\ c{\isadigit{3}}{\isacharunderscore}{\kern0pt}hb{\isacharunderscore}{\kern0pt}all%
\isanewline%
}%
\SNIP{SIGA-Paper-Statements:thm:c3-hb-all-1}{%
\isa{{\isasymlbrakk}\isaconst{wfcW}\ {\isacharparenleft}{\kern0pt}\isaconst{wftx}\ \isafree{E}{\isacharparenright}{\kern0pt}\ \isavar{{\isasymGamma}}{\isacharsemicolon}{\kern0pt}\ \isavar{{\isasymGamma}}\ {\isasymVdash}\ \isavar{z}\ \isactrlbold N{\isasymrbrakk}\ {\isasymLongrightarrow}\ \isavar{{\isasymGamma}}\ {\isasymturnstile}\ \isaconst{c{\isadigit{3}}HbM}\ \isavar{z}}%
}%
\SNIP{SIGA-Paper-Statements:thm:c3-C-swap-0}{%
\isakeywordONE{thm}\isamarkupfalse%
\ c{\isadigit{3}}{\isacharunderscore}{\kern0pt}C{\isacharunderscore}{\kern0pt}swap%
\isanewline%
}%
\SNIP{SIGA-Paper-Statements:thm:c3-C-swap-1}{%
\isa{{\isasymlbrakk}\isavar{{\isasymGamma}}\ {\isasymturnstile}\ \isavar{z}\ \isactrlbold N{\isacharsemicolon}{\kern0pt}\ \isavar{{\isasymGamma}}\ {\isasymturnstile}\ \isavar{ka}\ \isactrlbold N{\isacharsemicolon}{\kern0pt}\ \isavar{{\isasymGamma}}\ {\isasymturnstile}\ \isavar{c}\ \isactrlbold N{\isacharsemicolon}{\kern0pt}\ \isavar{{\isasymGamma}}\ {\isasymturnstile}\ \isavar{a}\ \isactrlbold N{\isacharsemicolon}{\kern0pt}\ \isavar{{\isasymGamma}}\ {\isasymturnstile}\ \isavar{b}\ \isactrlbold N{\isacharsemicolon}{\kern0pt}\ \isavar{{\isasymGamma}}\ {\isasymturnstile}\ \isavar{va}\ \isactrlbold N{\isacharsemicolon}{\kern0pt}\ \isavar{{\isasymGamma}}\ {\isasymturnstile}\ \isavar{r}\ \isactrlbold N{\isacharsemicolon}{\kern0pt}\ \isavar{{\isasymGamma}}\ {\isasymturnstile}\ \isaconst{sigWfChk}\ \isactrlbold {\isasymcdot}\ \isaconst{updSubM}\ \isavar{z}\ \isavar{ka}\ \isavar{a}{\isacharsemicolon}{\kern0pt}\ \isavar{{\isasymGamma}}\ {\isasymturnstile}\ \isaconst{sigWfChk}\ \isactrlbold {\isasymcdot}\ \isaconst{updSubM}\ \isavar{z}\ \isavar{ka}\ \isavar{b}{\isacharsemicolon}{\kern0pt}\ \isavar{{\isasymGamma}}\ {\isasymturnstile}\ \isaconst{iWft}\ \isavar{c}\ \isactrlbold {\isasymnoteq}\ \isactrlbold {\isadigit{0}}{\isacharsemicolon}{\kern0pt}\ \isavar{{\isasymGamma}}\ {\isasymturnstile}\ \isaconst{fkiGz}\ \isactrlbold {\isasymcdot}\ \isavar{z}{\isacharsemicolon}{\kern0pt}\ \isavar{{\isasymGamma}}\ {\isasymturnstile}\ \isaconst{tV}\ \isaconst{trmTr}\ {\isacharparenleft}{\kern0pt}\isaconst{iSubM}\ {\isacharparenleft}{\kern0pt}\isaconst{updSubM}\ \isavar{z}\ \isavar{ka}\ \isavar{a}{\isacharparenright}{\kern0pt}\ {\isacharparenleft}{\kern0pt}\isaconst{cpPair}\ \isactrlbold {\isadigit{0}}\ \isavar{ka}{\isacharparenright}{\kern0pt}{\isacharparenright}{\kern0pt}\ \isavar{va}{\isacharsemicolon}{\kern0pt}\ \isavar{{\isasymGamma}}\ {\isasymturnstile}\ \isaconst{tV}\ \isaconst{trmTr}\ {\isacharparenleft}{\kern0pt}\isaconst{iSubM}\ {\isacharparenleft}{\kern0pt}\isaconst{updSubM}\ \isavar{z}\ \isavar{ka}\ \isavar{b}{\isacharparenright}{\kern0pt}\ {\isacharparenleft}{\kern0pt}\isaconst{cpPair}\ \isactrlbold {\isadigit{0}}\ \isavar{ka}{\isacharparenright}{\kern0pt}{\isacharparenright}{\kern0pt}\ \isavar{va}{\isacharsemicolon}{\kern0pt}\ \isavar{{\isasymGamma}}\ {\isasymturnstile}\ \isaconst{tV}\ \isaconst{trmTr}\ {\isacharparenleft}{\kern0pt}\isaconst{iSubM}\ {\isacharparenleft}{\kern0pt}\isaconst{updSubM}\ \isavar{z}\ \isavar{ka}\ \isavar{a}{\isacharparenright}{\kern0pt}\ \isavar{c}{\isacharparenright}{\kern0pt}\ \isavar{r}{\isacharsemicolon}{\kern0pt}\ \isaconst{wft}\ \isavar{z}{\isacharsemicolon}{\kern0pt}\ \isaconst{wft}\ \isavar{ka}{\isacharsemicolon}{\kern0pt}\ \isaconst{wft}\ \isavar{c}{\isacharsemicolon}{\kern0pt}\ \isaconst{wft}\ \isavar{a}{\isacharsemicolon}{\kern0pt}\ \isaconst{wft}\ \isavar{b}{\isacharsemicolon}{\kern0pt}\ \isaconst{wft}\ \isavar{va}{\isacharsemicolon}{\kern0pt}\ \isaconst{wft}\ \isavar{r}{\isasymrbrakk}\ {\isasymLongrightarrow}\ \isavar{{\isasymGamma}}\ {\isasymturnstile}\ \isaconst{tV}\ \isaconst{trmTr}\ {\isacharparenleft}{\kern0pt}\isaconst{iSubM}\ {\isacharparenleft}{\kern0pt}\isaconst{updSubM}\ \isavar{z}\ \isavar{ka}\ \isavar{b}{\isacharparenright}{\kern0pt}\ \isavar{c}{\isacharparenright}{\kern0pt}\ \isavar{r}}%
}%
\SNIP{SIGA-Paper-Statements:thm:c3-app-swap-0}{%
\isakeywordONE{thm}\isamarkupfalse%
\ c{\isadigit{3}}{\isacharunderscore}{\kern0pt}app{\isacharunderscore}{\kern0pt}swap%
\isanewline%
}%
\SNIP{SIGA-Paper-Statements:thm:c3-app-swap-1}{%
\isa{{\isasymlbrakk}\isavar{{\isasymTheta}}\ {\isasymturnstile}\ \isavar{z}\ \isactrlbold N{\isacharsemicolon}{\kern0pt}\ \isavar{{\isasymTheta}}\ {\isasymturnstile}\ \isaconst{fkiGz}\ \isactrlbold {\isasymcdot}\ \isavar{z}{\isacharsemicolon}{\kern0pt}\ \isavar{{\isasymTheta}}\ {\isasymturnstile}\ \isavar{f}\ \isactrlbold N{\isacharsemicolon}{\kern0pt}\ \isavar{{\isasymTheta}}\ {\isasymturnstile}\ \isaconst{iWft}\ \isavar{f}\ \isactrlbold {\isasymnoteq}\ \isactrlbold {\isadigit{0}}{\isacharsemicolon}{\kern0pt}\ \isavar{{\isasymTheta}}\ {\isasymturnstile}\ \isavar{a}\ \isactrlbold N{\isacharsemicolon}{\kern0pt}\ \isavar{{\isasymTheta}}\ {\isasymturnstile}\ \isaconst{iWft}\ \isavar{a}\ \isactrlbold {\isasymnoteq}\ \isactrlbold {\isadigit{0}}{\isacharsemicolon}{\kern0pt}\ \isavar{{\isasymTheta}}\ {\isasymturnstile}\ \isaconst{iIsCode}\ \isavar{a}\ \isactrlbold {\isasymnoteq}\ \isactrlbold {\isadigit{0}}{\isacharsemicolon}{\kern0pt}\ \isavar{{\isasymTheta}}\ {\isasymturnstile}\ \isavar{b}\ \isactrlbold N{\isacharsemicolon}{\kern0pt}\ \isavar{{\isasymTheta}}\ {\isasymturnstile}\ \isaconst{iWft}\ \isavar{b}\ \isactrlbold {\isasymnoteq}\ \isactrlbold {\isadigit{0}}{\isacharsemicolon}{\kern0pt}\ \isavar{{\isasymTheta}}\ {\isasymturnstile}\ \isaconst{iIsCode}\ \isavar{b}\ \isactrlbold {\isasymnoteq}\ \isactrlbold {\isadigit{0}}{\isacharsemicolon}{\kern0pt}\ \isavar{{\isasymTheta}}\ {\isasymturnstile}\ \isavar{n}\ \isactrlbold N{\isacharsemicolon}{\kern0pt}\ \isavar{{\isasymTheta}}\ {\isasymturnstile}\ \isaconst{tV}\ \isaconst{trmTr}\ \isavar{a}\ \isavar{n}{\isacharsemicolon}{\kern0pt}\ \isavar{{\isasymTheta}}\ {\isasymturnstile}\ \isaconst{tV}\ \isaconst{trmTr}\ \isavar{b}\ \isavar{n}{\isacharsemicolon}{\kern0pt}\ \isavar{{\isasymTheta}}\ {\isasymturnstile}\ \isavar{r}\ \isactrlbold N{\isacharsemicolon}{\kern0pt}\ \isavar{{\isasymTheta}}\ {\isasymturnstile}\ \isaconst{tV}\ \isaconst{trmTr}\ {\isacharparenleft}{\kern0pt}\isaconst{mkAppS}\ {\isacharparenleft}{\kern0pt}\isaconst{iSubM}\ \isavar{z}\ \isavar{f}{\isacharparenright}{\kern0pt}\ \isavar{a}{\isacharparenright}{\kern0pt}\ \isavar{r}{\isacharsemicolon}{\kern0pt}\ \isaconst{wft}\ \isavar{z}{\isacharsemicolon}{\kern0pt}\ \isaconst{wft}\ \isavar{f}{\isacharsemicolon}{\kern0pt}\ \isaconst{wft}\ \isavar{a}{\isacharsemicolon}{\kern0pt}\ \isaconst{wft}\ \isavar{b}{\isacharsemicolon}{\kern0pt}\ \isaconst{wft}\ \isavar{n}{\isacharsemicolon}{\kern0pt}\ \isaconst{wft}\ \isavar{r}{\isasymrbrakk}\ {\isasymLongrightarrow}\ \isavar{{\isasymTheta}}\ {\isasymturnstile}\ \isaconst{tV}\ \isaconst{trmTr}\ {\isacharparenleft}{\kern0pt}\isaconst{mkAppS}\ {\isacharparenleft}{\kern0pt}\isaconst{iSubM}\ \isavar{z}\ \isavar{f}{\isacharparenright}{\kern0pt}\ \isavar{b}{\isacharparenright}{\kern0pt}\ \isavar{r}}%
}%
\SNIP{SIGA-Paper-Statements:thm:c3-nd-pad-0}{%
\isakeywordONE{thm}\isamarkupfalse%
\ c{\isadigit{3}}{\isacharunderscore}{\kern0pt}nd{\isacharunderscore}{\kern0pt}pad%
\isanewline%
}%
\SNIP{SIGA-Paper-Statements:thm:c3-nd-pad-1}{%
\isa{{\isasymlbrakk}\isaconst{wfcW}\ {\isacharparenleft}{\kern0pt}\isaconst{wftx}\ \isafree{E}{\isacharparenright}{\kern0pt}\ \isavar{{\isasymGamma}}{\isacharsemicolon}{\kern0pt}\ \isavar{{\isasymGamma}}\ {\isasymturnstile}\ \isavar{j}\ \isactrlbold N{\isacharsemicolon}{\kern0pt}\ \isavar{{\isasymGamma}}\ {\isasymturnstile}\ \isavar{K}\ \isactrlbold N{\isacharsemicolon}{\kern0pt}\ \isavar{{\isasymGamma}}\ {\isasymturnstile}\ \isaconst{gapSub}\ {\isacharparenleft}{\kern0pt}\isactrlbold S\ \isavar{j}{\isacharparenright}{\kern0pt}\ \isavar{K}\ \isactrlbold {\isacharequal}{\kern0pt}\ \isactrlbold {\isadigit{0}}{\isacharsemicolon}{\kern0pt}\ \isavar{{\isasymGamma}}\ {\isasymturnstile}\ \isaconst{c{\isadigit{3}}NdG}\ \isavar{j}\ \isavar{K}{\isacharsemicolon}{\kern0pt}\ \isaconst{wft}\ \isavar{j}{\isacharsemicolon}{\kern0pt}\ \isaconst{wft}\ \isavar{K}{\isasymrbrakk}\ {\isasymLongrightarrow}\ \isavar{{\isasymGamma}}\ {\isasymturnstile}\ \isaconst{c{\isadigit{3}}NdG}\ \isavar{j}\ {\isacharparenleft}{\kern0pt}\isactrlbold S\ \isavar{j}{\isacharparenright}{\kern0pt}}%
}%
\SNIP{SIGA-Paper-Statements:thm:c3-ct-I-0}{%
\isakeywordONE{thm}\isamarkupfalse%
\ c{\isadigit{3}}{\isacharunderscore}{\kern0pt}ct{\isacharunderscore}{\kern0pt}I%
\isanewline%
}%
\SNIP{SIGA-Paper-Statements:thm:c3-ct-I-1}{%
\isa{{\isasymlbrakk}\isaconst{wfcW}\ {\isacharparenleft}{\kern0pt}\isaconst{wftx}\ \isafree{E}{\isacharparenright}{\kern0pt}\ \isavar{{\isasymGamma}}{\isacharsemicolon}{\kern0pt}\ \isavar{{\isasymGamma}}\ {\isasymturnstile}\ \isaconst{c{\isadigit{3}}AllT}\ {\isacharparenleft}{\kern0pt}\isaconst{cpSnd}\ \isavar{k}{\isacharparenright}{\kern0pt}{\isacharsemicolon}{\kern0pt}\ \isavar{{\isasymGamma}}\ {\isasymturnstile}\ \isavar{k}\ \isactrlbold N{\isacharsemicolon}{\kern0pt}\ \isavar{{\isasymGamma}}\ {\isasymturnstile}\ \isavar{z}\ \isactrlbold N{\isacharsemicolon}{\kern0pt}\ \isavar{{\isasymGamma}}\ {\isasymturnstile}\ \isaconst{fkiGz}\ \isactrlbold {\isasymcdot}\ \isavar{z}{\isacharsemicolon}{\kern0pt}\ \isavar{{\isasymGamma}}\ {\isasymturnstile}\ \isaconst{cmp}\ \isaconst{allClIdx}\ \isactrlbold {\isasymcdot}\ \isavar{z}\ \isactrlbold {\isasymcdot}\ {\isacharparenleft}{\kern0pt}\isactrlbold S\ \isavar{k}{\isacharparenright}{\kern0pt}\ \isactrlbold {\isasymnoteq}\ \isactrlbold {\isadigit{0}}{\isacharsemicolon}{\kern0pt}\ \isavar{{\isasymGamma}}\ {\isasymturnstile}\ \isaconst{HypT}\ \isaconst{trmTr}\ \isavar{z}\ {\isacharparenleft}{\kern0pt}\isaconst{cpFst}\ {\isacharparenleft}{\kern0pt}\isaconst{cpFst}\ \isavar{k}{\isacharparenright}{\kern0pt}{\isacharparenright}{\kern0pt}{\isacharsemicolon}{\kern0pt}\ \isavar{{\isasymGamma}}\ {\isasymturnstile}\ \isaconst{cmp}\ {\isacharparenleft}{\kern0pt}\isaconst{validChkD}\ \isavar{Dt}{\isacharparenright}{\kern0pt}\ \isactrlbold {\isasymcdot}\ {\isacharparenleft}{\kern0pt}\isactrlbold S\ \isavar{k}{\isacharparenright}{\kern0pt}\ \isactrlbold {\isasymcdot}\ {\isacharparenleft}{\kern0pt}\isactrlbold S\ \isavar{k}{\isacharparenright}{\kern0pt}\ \isactrlbold {\isacharequal}{\kern0pt}\ \isactrlbold n\isaconst{Suc}\ {\isadigit{0}}{\isacharsemicolon}{\kern0pt}\ \isaconst{wft}\ \isavar{z}{\isacharsemicolon}{\kern0pt}\ \isaconst{wft}\ \isavar{k}{\isasymrbrakk}\ {\isasymLongrightarrow}\ \isavar{{\isasymGamma}}\ {\isasymturnstile}\ \isaconst{c{\isadigit{3}}CtF}\ \isavar{z}\ \isavar{k}}%
}%
\SNIP{SIGA-Paper-Statements:thm:c3-snd-of-R-0}{%
\isakeywordONE{thm}\isamarkupfalse%
\ c{\isadigit{3}}{\isacharunderscore}{\kern0pt}snd{\isacharunderscore}{\kern0pt}of{\isacharunderscore}{\kern0pt}R%
\isanewline%
}%
\SNIP{SIGA-Paper-Statements:thm:c3-snd-of-R-1}{%
\isa{\isaconst{c{\isadigit{3}}SndR}\ \isavar{Dt}\ \isavar{idx}\ {\isasymLongrightarrow}\ \isaconst{c{\isadigit{3}}Snd}\ \isavar{Dt}\ \isavar{idx}}%
}%
\SNIP{SIGA-Paper-Statements:thm:c3-snd-of-RP-0}{%
\isakeywordONE{thm}\isamarkupfalse%
\ c{\isadigit{3}}{\isacharunderscore}{\kern0pt}snd{\isacharunderscore}{\kern0pt}of{\isacharunderscore}{\kern0pt}RP%
\isanewline%
}%
\SNIP{SIGA-Paper-Statements:thm:c3-snd-of-RP-1}{%
\isa{{\isasymlbrakk}\isaconst{c{\isadigit{3}}SndRP}\ \isavar{Dt}\ \isavar{idx}\ \isavar{P}{\isacharsemicolon}{\kern0pt}\ {\isasymAnd}\isabound{k}\ \isabound{z}{\isachardot}{\kern0pt}\ {\isasymlbrakk}\isaconst{wft}\ \isabound{k}{\isacharsemicolon}{\kern0pt}\ \isaconst{wft}\ \isabound{z}{\isasymrbrakk}\ {\isasymLongrightarrow}\ \isaconst{wft}\ {\isacharparenleft}{\kern0pt}\isavar{P}\ \isabound{k}\ \isabound{z}{\isacharparenright}{\kern0pt}{\isacharsemicolon}{\kern0pt}\ {\isasymAnd}\isabound{{\isasymTheta}}\ \isabound{k}\ \isabound{z}{\isachardot}{\kern0pt}\ {\isasymlbrakk}\isaconst{wfcW}\ {\isacharparenleft}{\kern0pt}\isaconst{wftx}\ \isafree{E}{\isacharparenright}{\kern0pt}\ \isabound{{\isasymTheta}}{\isacharsemicolon}{\kern0pt}\ \isaconst{wft}\ \isabound{k}{\isacharsemicolon}{\kern0pt}\ \isaconst{wft}\ \isabound{z}{\isacharsemicolon}{\kern0pt}\ \isabound{{\isasymTheta}}\ {\isasymturnstile}\ \isabound{k}\ \isactrlbold N{\isacharsemicolon}{\kern0pt}\ \isabound{{\isasymTheta}}\ {\isasymturnstile}\ \isabound{z}\ \isactrlbold N{\isacharsemicolon}{\kern0pt}\ \isabound{{\isasymTheta}}\ {\isasymturnstile}\ \isaconst{fkiGz}\ \isactrlbold {\isasymcdot}\ \isabound{z}{\isacharsemicolon}{\kern0pt}\ \isabound{{\isasymTheta}}\ {\isasymturnstile}\ \isaconst{cmp}\ \isaconst{allClIdx}\ \isactrlbold {\isasymcdot}\ \isabound{z}\ \isactrlbold {\isasymcdot}\ {\isacharparenleft}{\kern0pt}\isactrlbold S\ \isabound{k}{\isacharparenright}{\kern0pt}\ \isactrlbold {\isasymnoteq}\ \isactrlbold {\isadigit{0}}{\isacharsemicolon}{\kern0pt}\ \isabound{{\isasymTheta}}\ {\isasymturnstile}\ \isaconst{HypT}\ \isaconst{trmTr}\ \isabound{z}\ {\isacharparenleft}{\kern0pt}\isaconst{cpFst}\ {\isacharparenleft}{\kern0pt}\isaconst{cpFst}\ \isabound{k}{\isacharparenright}{\kern0pt}{\isacharparenright}{\kern0pt}{\isacharsemicolon}{\kern0pt}\ \isabound{{\isasymTheta}}\ {\isasymturnstile}\ \isaconst{c{\isadigit{3}}AllT}\ {\isacharparenleft}{\kern0pt}\isaconst{cpSnd}\ \isabound{k}{\isacharparenright}{\kern0pt}{\isacharsemicolon}{\kern0pt}\ \isabound{{\isasymTheta}}\ {\isasymturnstile}\ \isaconst{cmp}\ {\isacharparenleft}{\kern0pt}\isaconst{validChkD}\ \isavar{Dt}{\isacharparenright}{\kern0pt}\ \isactrlbold {\isasymcdot}\ {\isacharparenleft}{\kern0pt}\isactrlbold S\ \isabound{k}{\isacharparenright}{\kern0pt}\ \isactrlbold {\isasymcdot}\ {\isacharparenleft}{\kern0pt}\isactrlbold S\ \isabound{k}{\isacharparenright}{\kern0pt}\ \isactrlbold {\isacharequal}{\kern0pt}\ \isactrlbold n\isaconst{Suc}\ {\isadigit{0}}{\isacharsemicolon}{\kern0pt}\ \isabound{{\isasymTheta}}\ {\isasymturnstile}\ \isavar{P}\ \isabound{k}\ \isabound{z}{\isasymrbrakk}\ {\isasymLongrightarrow}\ \isabound{{\isasymTheta}}\ {\isasymturnstile}\ \isaconst{tV}\ \isaconst{trmTr}\ {\isacharparenleft}{\kern0pt}\isaconst{iSubM}\ \isabound{z}\ {\isacharparenleft}{\kern0pt}\isaconst{cpSnd}\ {\isacharparenleft}{\kern0pt}\isaconst{cpFst}\ \isabound{k}{\isacharparenright}{\kern0pt}{\isacharparenright}{\kern0pt}{\isacharparenright}{\kern0pt}\ {\isacharparenleft}{\kern0pt}\isactrlbold n\isaconst{Suc}\ {\isadigit{0}}{\isacharparenright}{\kern0pt}{\isasymrbrakk}\ {\isasymLongrightarrow}\ \isaconst{c{\isadigit{3}}Snd}\ \isavar{Dt}\ \isavar{idx}}%
}%
\SNIP{SIGA-Paper-Statements:thm:c3-tr-ind-0}{%
\isakeywordONE{thm}\isamarkupfalse%
\ c{\isadigit{3}}{\isacharunderscore}{\kern0pt}tr{\isacharunderscore}{\kern0pt}ind%
\isanewline%
}%
\SNIP{SIGA-Paper-Statements:thm:c3-tr-ind-1}{%
\isa{{\isasymlbrakk}\isaconst{wfcW}\ {\isacharparenleft}{\kern0pt}\isaconst{wftx}\ \isafree{E}{\isacharparenright}{\kern0pt}\ \isavar{{\isasymGamma}}{\isacharsemicolon}{\kern0pt}\ \isaconst{wft}\ \isavar{c}{\isacharsemicolon}{\kern0pt}\ \isavar{{\isasymGamma}}\ {\isasymturnstile}\ \isaconst{trmTr}\ \isactrlbold {\isasymcdot}\ \isavar{x}{\isacharsemicolon}{\kern0pt}\ \isavar{{\isasymGamma}}\ {\isasymturnstile}\ \isavar{x}\ \isactrlbold N{\isacharsemicolon}{\kern0pt}\ \isaconst{wft}\ \isavar{x}{\isacharsemicolon}{\kern0pt}\ {\isasymAnd}\isabound{{\isasymDelta}}\ \isabound{z}{\isachardot}{\kern0pt}\ {\isasymlbrakk}\isaconst{wfcW}\ {\isacharparenleft}{\kern0pt}\isaconst{wftx}\ \isafree{E}{\isacharparenright}{\kern0pt}\ \isabound{{\isasymDelta}}{\isacharsemicolon}{\kern0pt}\ {\isasymAnd}\isabound{{\isasymphi}}{\isachardot}{\kern0pt}\ \isavar{{\isasymGamma}}\ {\isasymturnstile}\ \isabound{{\isasymphi}}\ {\isasymLongrightarrow}\ \isabound{{\isasymDelta}}\ {\isasymturnstile}\ \isabound{{\isasymphi}}{\isacharsemicolon}{\kern0pt}\ \isaconst{wft}\ \isabound{z}{\isacharsemicolon}{\kern0pt}\ \isabound{{\isasymDelta}}\ {\isasymturnstile}\ \isabound{z}\ \isactrlbold N{\isacharsemicolon}{\kern0pt}\ \isaconst{wft}\ {\isacharparenleft}{\kern0pt}\isaconst{case{\isacharunderscore}{\kern0pt}nat}\ \isabound{z}\ {\isacharparenleft}{\kern0pt}\isaconst{case{\isacharunderscore}{\kern0pt}nat}\ {\isacharparenleft}{\kern0pt}\isactrlbold {\isasymlambda}\isavar{c}{\isacharparenright}{\kern0pt}\ \isaconst{trmVar}{\isacharparenright}{\kern0pt}\ {\isasymdownharpoonleft}\ \isaconst{trPhi}{\isacharparenright}{\kern0pt}{\isacharsemicolon}{\kern0pt}\ \isabound{{\isasymDelta}}\ {\isasymturnstile}\ \isaconst{case{\isacharunderscore}{\kern0pt}nat}\ \isabound{z}\ {\isacharparenleft}{\kern0pt}\isaconst{case{\isacharunderscore}{\kern0pt}nat}\ {\isacharparenleft}{\kern0pt}\isactrlbold {\isasymlambda}\isavar{c}{\isacharparenright}{\kern0pt}\ \isaconst{trmVar}{\isacharparenright}{\kern0pt}\ {\isasymdownharpoonleft}\ \isaconst{trPhi}{\isasymrbrakk}\ {\isasymLongrightarrow}\ \isabound{{\isasymDelta}}\ {\isasymturnstile}\ \isaconst{bsub}\ \isabound{z}\ \isavar{c}{\isasymrbrakk}\ {\isasymLongrightarrow}\ \isavar{{\isasymGamma}}\ {\isasymturnstile}\ \isaconst{bsub}\ \isavar{x}\ \isavar{c}}%
}%
\SNIP{SIGA-Paper-Statements:thm:c3-T-gen-0}{%
\isakeywordONE{thm}\isamarkupfalse%
\ c{\isadigit{3}}{\isacharunderscore}{\kern0pt}T{\isacharunderscore}{\kern0pt}gen%
\isanewline%
}%
\SNIP{SIGA-Paper-Statements:thm:c3-T-gen-1}{%
\isa{{\isasymlbrakk}\isaconst{fcTp}\ \isavar{G}\ \isavar{Q}\ \isavar{B{\isadigit{1}}{\isachardot}{\kern0pt}{\isadigit{0}}}\ \isavar{PHI}\ \isavar{S{\isadigit{0}}L}\ \isavar{H}\ \isavar{S{\isadigit{0}}{\isachardot}{\kern0pt}{\isadigit{0}}}{\isacharsemicolon}{\kern0pt}\ \isaconst{wfcW}\ {\isacharparenleft}{\kern0pt}\isaconst{wftx}\ \isafree{E}{\isacharparenright}{\kern0pt}\ \isavar{{\isasymGamma}}{\isacharsemicolon}{\kern0pt}\ \isavar{{\isasymGamma}}\ {\isasymturnstile}\ \isavar{m}\ \isactrlbold N{\isacharsemicolon}{\kern0pt}\ \isaconst{wft}\ \isavar{m}{\isacharsemicolon}{\kern0pt}\ \isavar{{\isasymGamma}}\ {\isasymturnstile}\ \isavar{H}{\isacharsemicolon}{\kern0pt}\ \isavar{{\isasymGamma}}\ {\isasymturnstile}\ \isaconst{c{\isadigit{3}}Clo}\ \isavar{Q}\ \isavar{PHI}\ \isavar{S{\isadigit{0}}L}{\isacharsemicolon}{\kern0pt}\ \isavar{{\isasymGamma}}\ {\isasymturnstile}\ \isaconst{trV}\ {\isacharparenleft}{\kern0pt}\isaconst{mkAppS}\ \isavar{G}\ {\isacharparenleft}{\kern0pt}\isaconst{trNumC}\ \isavar{m}{\isacharparenright}{\kern0pt}{\isacharparenright}{\kern0pt}\ {\isacharparenleft}{\kern0pt}\isactrlbold n\isaconst{Suc}\ {\isadigit{0}}{\isacharparenright}{\kern0pt}{\isasymrbrakk}\ {\isasymLongrightarrow}\ \isavar{{\isasymGamma}}\ {\isasymturnstile}\ \isaconst{trV}\ {\isacharparenleft}{\kern0pt}\isaconst{mkAppS}\ \isavar{Q}\ {\isacharparenleft}{\kern0pt}\isaconst{trNumC}\ \isavar{m}{\isacharparenright}{\kern0pt}{\isacharparenright}{\kern0pt}\ {\isacharparenleft}{\kern0pt}\isactrlbold n\isaconst{Suc}\ {\isadigit{0}}{\isacharparenright}{\kern0pt}}%
}%
\SNIP{SIGA-Paper-Statements:thm:c3-GAP-I-0}{%
\isakeywordONE{thm}\isamarkupfalse%
\ c{\isadigit{3}}{\isacharunderscore}{\kern0pt}GAP{\isacharunderscore}{\kern0pt}I%
\isanewline%
}%
\SNIP{SIGA-Paper-Statements:thm:c3-GAP-I-1}{%
\isa{{\isasymlbrakk}\isaconst{fcPS}\ \isavar{L}{\isacharsemicolon}{\kern0pt}\ \isaconst{fcPS}\ \isavar{R}{\isacharsemicolon}{\kern0pt}\ \isaconst{fcPS}\ \isavar{Gt}{\isacharsemicolon}{\kern0pt}\ \isaconst{fcPS}\ \isavar{Sg}{\isacharsemicolon}{\kern0pt}\ \isaconst{Syntax{\isacharunderscore}{\kern0pt}Term{\isachardot}{\kern0pt}closed}\ \isavar{v}{\isacharsemicolon}{\kern0pt}\ \isaconst{wft}\ \isavar{v}{\isacharsemicolon}{\kern0pt}\ {\isasymAnd}\isabound{{\isasymDelta}}{\isachardot}{\kern0pt}\ \isaconst{entails}\ \isabound{{\isasymDelta}}\ {\isacharparenleft}{\kern0pt}\isavar{v}\ \isactrlbold N{\isacharparenright}{\kern0pt}{\isacharsemicolon}{\kern0pt}\ \isaconst{wfcW}\ {\isacharparenleft}{\kern0pt}\isaconst{wftx}\ \isafree{E}{\isacharparenright}{\kern0pt}\ \isavar{{\isasymGamma}}{\isacharsemicolon}{\kern0pt}\ \isavar{{\isasymGamma}}\ {\isasymturnstile}\ \isavar{p}\ \isactrlbold N{\isacharsemicolon}{\kern0pt}\ \isavar{{\isasymGamma}}\ {\isasymturnstile}\ \isavar{G}\ \isactrlbold N{\isacharsemicolon}{\kern0pt}\ \isavar{{\isasymGamma}}\ {\isasymturnstile}\ \isavar{Q}\ \isactrlbold N{\isacharsemicolon}{\kern0pt}\ \isaconst{wft}\ \isavar{p}{\isacharsemicolon}{\kern0pt}\ \isaconst{wft}\ \isavar{G}{\isacharsemicolon}{\kern0pt}\ \isaconst{wft}\ \isavar{Q}{\isacharsemicolon}{\kern0pt}\ {\isasymAnd}\isabound{{\isasymDelta}}\ \isabound{c}{\isachardot}{\kern0pt}\ {\isasymlbrakk}\isaconst{wfcW}\ {\isacharparenleft}{\kern0pt}\isaconst{wftx}\ \isafree{E}{\isacharparenright}{\kern0pt}\ \isabound{{\isasymDelta}}{\isacharsemicolon}{\kern0pt}\ {\isasymAnd}\isabound{{\isasymphi}}{\isachardot}{\kern0pt}\ \isavar{{\isasymGamma}}\ {\isasymturnstile}\ \isabound{{\isasymphi}}\ {\isasymLongrightarrow}\ \isabound{{\isasymDelta}}\ {\isasymturnstile}\ \isabound{{\isasymphi}}{\isacharsemicolon}{\kern0pt}\ \isaconst{wft}\ \isabound{c}{\isacharsemicolon}{\kern0pt}\ \isabound{{\isasymDelta}}\ {\isasymturnstile}\ \isabound{c}\ \isactrlbold N{\isacharsemicolon}{\kern0pt}\ \isabound{{\isasymDelta}}\ {\isasymturnstile}\ \isaconst{cpFst}\ \isavar{p}\ \isactrlbold {\isacharequal}{\kern0pt}\ \isactrlbold {\isadigit{0}}{\isacharsemicolon}{\kern0pt}\ \isabound{{\isasymDelta}}\ {\isasymturnstile}\ \isaconst{cpSnd}\ {\isacharparenleft}{\kern0pt}\isaconst{cpSnd}\ \isavar{p}{\isacharparenright}{\kern0pt}\ \isactrlbold {\isacharequal}{\kern0pt}\ \isavar{v}{\isacharsemicolon}{\kern0pt}\ \isabound{{\isasymDelta}}\ {\isasymturnstile}\ \isaconst{cpFst}\ {\isacharparenleft}{\kern0pt}\isaconst{cpSnd}\ \isavar{p}{\isacharparenright}{\kern0pt}\ \isactrlbold {\isacharequal}{\kern0pt}\ \isavar{L}\ \isavar{G}\ \isavar{Q}\ \isabound{c}{\isacharsemicolon}{\kern0pt}\ \isabound{{\isasymDelta}}\ {\isasymturnstile}\ \isaconst{sigWfGnChk}\ \isactrlbold {\isasymcdot}\ \isavar{Sg}\ \isavar{G}\ \isavar{Q}\ \isabound{c}{\isacharsemicolon}{\kern0pt}\ \isabound{{\isasymDelta}}\ {\isasymturnstile}\ \isavar{Gt}\ \isavar{G}\ \isavar{Q}\ \isabound{c}\ \isactrlbold {\isasymnoteq}\ \isactrlbold {\isadigit{0}}{\isasymrbrakk}\ {\isasymLongrightarrow}\ \isabound{{\isasymDelta}}\ {\isasymturnstile}\ \isaconst{trV}\ {\isacharparenleft}{\kern0pt}\isavar{R}\ \isavar{G}\ \isavar{Q}\ \isabound{c}{\isacharparenright}{\kern0pt}\ \isavar{v}{\isasymrbrakk}\ {\isasymLongrightarrow}\ \isavar{{\isasymGamma}}\ {\isasymturnstile}\ \isaconst{fcGAP}\ \isavar{L}\ \isavar{R}\ \isavar{Gt}\ \isavar{Sg}\ \isavar{v}\ \isavar{G}\ \isavar{Q}\ \isavar{p}}%
}%
\SNIP{SIGA-Paper-Statements:thm:c3-arm-clo-0}{%
\isakeywordONE{thm}\isamarkupfalse%
\ c{\isadigit{3}}{\isacharunderscore}{\kern0pt}arm{\isacharunderscore}{\kern0pt}clo%
\isanewline%
}%
\SNIP{SIGA-Paper-Statements:thm:c3-arm-clo-1}{%
\isa{{\isasymlbrakk}\isaconst{wfcW}\ {\isacharparenleft}{\kern0pt}\isaconst{wftx}\ \isafree{E}{\isacharparenright}{\kern0pt}\ \isavar{{\isasymTheta}}{\isacharsemicolon}{\kern0pt}\ \isavar{{\isasymTheta}}\ {\isasymturnstile}\ \isaconst{fcAnd}\ {\isacharparenleft}{\kern0pt}\isaconst{fcDL}\ \isavar{z}\ \isavar{k}\ \isavar{zA}\ \isavar{zB}\ \isavar{ni}\ \isavar{n}{\isacharparenright}{\kern0pt}{\isacharsemicolon}{\kern0pt}\ \isavar{{\isasymTheta}}\ {\isasymturnstile}\ \isaconst{c{\isadigit{3}}AllT}\ {\isacharparenleft}{\kern0pt}\isaconst{cpSnd}\ \isavar{k}{\isacharparenright}{\kern0pt}{\isacharsemicolon}{\kern0pt}\ \isavar{{\isasymTheta}}\ {\isasymturnstile}\ \isaconst{cmp}\ {\isacharparenleft}{\kern0pt}\isaconst{validChkD}\ {\isacharparenleft}{\kern0pt}\isaconst{drvChkIdxG}\ {\isacharparenleft}{\kern0pt}\isaconst{drvChkList}\ {\isacharat}{\kern0pt}\ {\isacharbrackleft}{\kern0pt}\isaconst{chkGfixIdx}{\isacharbrackright}{\kern0pt}{\isacharparenright}{\kern0pt}{\isacharparenright}{\kern0pt}{\isacharparenright}{\kern0pt}\ \isactrlbold {\isasymcdot}\ {\isacharparenleft}{\kern0pt}\isactrlbold S\ \isavar{k}{\isacharparenright}{\kern0pt}\ \isactrlbold {\isasymcdot}\ {\isacharparenleft}{\kern0pt}\isactrlbold S\ \isavar{k}{\isacharparenright}{\kern0pt}\ \isactrlbold {\isacharequal}{\kern0pt}\ \isactrlbold n\isaconst{Suc}\ {\isadigit{0}}{\isacharsemicolon}{\kern0pt}\ \isavar{{\isasymTheta}}\ {\isasymturnstile}\ \isaconst{cmp}\ \isaconst{allClIdx}\ \isactrlbold {\isasymcdot}\ \isavar{z}\ \isactrlbold {\isasymcdot}\ {\isacharparenleft}{\kern0pt}\isactrlbold S\ \isavar{k}{\isacharparenright}{\kern0pt}\ \isactrlbold {\isasymnoteq}\ \isactrlbold {\isadigit{0}}{\isacharsemicolon}{\kern0pt}\ \isavar{{\isasymTheta}}\ {\isasymturnstile}\ \isaconst{HypT}\ \isaconst{trmTr}\ \isavar{z}\ {\isacharparenleft}{\kern0pt}\isaconst{cpFst}\ {\isacharparenleft}{\kern0pt}\isaconst{cpFst}\ \isavar{k}{\isacharparenright}{\kern0pt}{\isacharparenright}{\kern0pt}{\isacharsemicolon}{\kern0pt}\ \isaconst{wft}\ \isavar{z}{\isacharsemicolon}{\kern0pt}\ \isaconst{wft}\ \isavar{k}{\isacharsemicolon}{\kern0pt}\ \isaconst{wft}\ \isavar{zA}{\isacharsemicolon}{\kern0pt}\ \isaconst{wft}\ \isavar{zB}{\isacharsemicolon}{\kern0pt}\ \isaconst{wft}\ \isavar{ni}{\isacharsemicolon}{\kern0pt}\ \isaconst{wft}\ \isavar{n}{\isasymrbrakk}\ {\isasymLongrightarrow}\ \isavar{{\isasymTheta}}\ {\isasymturnstile}\ \isaconst{c{\isadigit{3}}Clo}\ {\isacharparenleft}{\kern0pt}\isaconst{fcQC}\ \isavar{z}\ {\isacharparenleft}{\kern0pt}\isaconst{cmp}\ \isaconst{submPHdIdx}\ \isactrlbold {\isasymcdot}\ \isaconst{cpPair}\ {\isacharparenleft}{\kern0pt}\isactrlbold n{\isasymlbrace}\isactrlbold v\isactrlsub {\isadigit{0}}{\isasymrbrace}{\isacharparenright}{\kern0pt}\ {\isacharparenleft}{\kern0pt}\isactrlbold S\ \isavar{ni}{\isacharparenright}{\kern0pt}\ \isactrlbold {\isasymcdot}\ \isaconst{cpPair}\ \isactrlbold {\isadigit{0}}\ {\isacharparenleft}{\kern0pt}\isaconst{cmp}\ \isaconst{liftPHdIdx}\ \isactrlbold {\isasymcdot}\ {\isacharparenleft}{\kern0pt}\isactrlbold n{\isadigit{1}}{\isacharparenright}{\kern0pt}\ \isactrlbold {\isasymcdot}\ \isaconst{cpPair}\ \isactrlbold {\isadigit{0}}\ {\isacharparenleft}{\kern0pt}\isaconst{cpSnd}\ {\isacharparenleft}{\kern0pt}\isaconst{trmPredR}\ {\isacharparenleft}{\kern0pt}\isaconst{cmp}\ \isaconst{opt{\isacharunderscore}{\kern0pt}hd{\isacharunderscore}{\kern0pt}encIdx}\ \isactrlbold {\isasymcdot}\ \isaconst{lstDrop}\ {\isacharparenleft}{\kern0pt}\isaconst{cpSnd}\ \isavar{k}{\isacharparenright}{\kern0pt}\ \isavar{zB}\ \isactrlbold {\isasymcdot}\ \isaconst{lstDrop}\ {\isacharparenleft}{\kern0pt}\isaconst{cpSnd}\ \isavar{k}{\isacharparenright}{\kern0pt}\ \isavar{zB}{\isacharparenright}{\kern0pt}{\isacharparenright}{\kern0pt}{\isacharparenright}{\kern0pt}{\isacharparenright}{\kern0pt}{\isacharparenright}{\kern0pt}{\isacharparenright}{\kern0pt}\ {\isacharparenleft}{\kern0pt}\isaconst{cpFst}\ {\isacharparenleft}{\kern0pt}\isaconst{trmPredR}\ {\isacharparenleft}{\kern0pt}\isaconst{cpSnd}\ {\isacharparenleft}{\kern0pt}\isaconst{cpSnd}\ {\isacharparenleft}{\kern0pt}\isaconst{cpSnd}\ {\isacharparenleft}{\kern0pt}\isaconst{cpFst}\ {\isacharparenleft}{\kern0pt}\isaconst{trmPredR}\ {\isacharparenleft}{\kern0pt}\isaconst{cpSnd}\ {\isacharparenleft}{\kern0pt}\isaconst{cpSnd}\ {\isacharparenleft}{\kern0pt}\isaconst{cpSnd}\ {\isacharparenleft}{\kern0pt}\isaconst{cmp}\ \isaconst{bsubPIdx}\ \isactrlbold {\isasymcdot}\ {\isacharparenleft}{\kern0pt}\isactrlbold n{\isasymlbrace}\isactrlbold v\isactrlsub {\isadigit{0}}{\isasymrbrace}{\isacharparenright}{\kern0pt}\ \isactrlbold {\isasymcdot}\ \isaconst{cpFst}\ {\isacharparenleft}{\kern0pt}\isaconst{trmPredR}\ {\isacharparenleft}{\kern0pt}\isaconst{cpSnd}\ {\isacharparenleft}{\kern0pt}\isaconst{cpSnd}\ {\isacharparenleft}{\kern0pt}\isaconst{cpSnd}\ {\isacharparenleft}{\kern0pt}\isaconst{cpFst}\ {\isacharparenleft}{\kern0pt}\isaconst{trmPredR}\ {\isacharparenleft}{\kern0pt}\isaconst{cpSnd}\ {\isacharparenleft}{\kern0pt}\isaconst{cpSnd}\ {\isacharparenleft}{\kern0pt}\isaconst{cpSnd}\ {\isacharparenleft}{\kern0pt}\isaconst{cpFst}\ {\isacharparenleft}{\kern0pt}\isaconst{trmPredR}\ {\isacharparenleft}{\kern0pt}\isaconst{cpSnd}\ {\isacharparenleft}{\kern0pt}\isaconst{cpSnd}\ {\isacharparenleft}{\kern0pt}\isaconst{cpSnd}\ {\isacharparenleft}{\kern0pt}\isaconst{cpFst}\ {\isacharparenleft}{\kern0pt}\isaconst{trmPredR}\ {\isacharparenleft}{\kern0pt}\isaconst{cpSnd}\ {\isacharparenleft}{\kern0pt}\isaconst{cpSnd}\ {\isacharparenleft}{\kern0pt}\isaconst{cpSnd}\ {\isacharparenleft}{\kern0pt}\isaconst{cpSnd}\ {\isacharparenleft}{\kern0pt}\isaconst{trmPredR}\ {\isacharparenleft}{\kern0pt}\isaconst{cmp}\ \isaconst{opt{\isacharunderscore}{\kern0pt}hd{\isacharunderscore}{\kern0pt}encIdx}\ \isactrlbold {\isasymcdot}\ \isaconst{lstDrop}\ {\isacharparenleft}{\kern0pt}\isaconst{cpSnd}\ \isavar{k}{\isacharparenright}{\kern0pt}\ \isavar{zA}\ \isactrlbold {\isasymcdot}\ \isaconst{lstDrop}\ {\isacharparenleft}{\kern0pt}\isaconst{cpSnd}\ \isavar{k}{\isacharparenright}{\kern0pt}\ \isavar{zA}{\isacharparenright}{\kern0pt}{\isacharparenright}{\kern0pt}{\isacharparenright}{\kern0pt}{\isacharparenright}{\kern0pt}{\isacharparenright}{\kern0pt}{\isacharparenright}{\kern0pt}{\isacharparenright}{\kern0pt}{\isacharparenright}{\kern0pt}{\isacharparenright}{\kern0pt}{\isacharparenright}{\kern0pt}{\isacharparenright}{\kern0pt}{\isacharparenright}{\kern0pt}{\isacharparenright}{\kern0pt}{\isacharparenright}{\kern0pt}{\isacharparenright}{\kern0pt}{\isacharparenright}{\kern0pt}{\isacharparenright}{\kern0pt}{\isacharparenright}{\kern0pt}{\isacharparenright}{\kern0pt}{\isacharparenright}{\kern0pt}{\isacharparenright}{\kern0pt}{\isacharparenright}{\kern0pt}{\isacharparenright}{\kern0pt}{\isacharparenright}{\kern0pt}{\isacharparenright}{\kern0pt}{\isacharparenright}{\kern0pt}{\isacharparenright}{\kern0pt}{\isacharparenright}{\kern0pt}{\isacharparenright}{\kern0pt}{\isacharparenright}{\kern0pt}{\isacharparenright}{\kern0pt}{\isacharparenright}{\kern0pt}{\isacharparenright}{\kern0pt}\ {\isacharparenleft}{\kern0pt}\isaconst{fcS{\isadigit{0}}L}\ \isavar{z}\ {\isacharparenleft}{\kern0pt}\isaconst{cpFst}\ {\isacharparenleft}{\kern0pt}\isaconst{trmPredR}\ {\isacharparenleft}{\kern0pt}\isaconst{cpSnd}\ {\isacharparenleft}{\kern0pt}\isaconst{cpSnd}\ {\isacharparenleft}{\kern0pt}\isaconst{cpSnd}\ {\isacharparenleft}{\kern0pt}\isaconst{cpFst}\ {\isacharparenleft}{\kern0pt}\isaconst{trmPredR}\ {\isacharparenleft}{\kern0pt}\isaconst{cpSnd}\ {\isacharparenleft}{\kern0pt}\isaconst{cpSnd}\ {\isacharparenleft}{\kern0pt}\isaconst{cpSnd}\ {\isacharparenleft}{\kern0pt}\isaconst{cmp}\ \isaconst{bsubPIdx}\ \isactrlbold {\isasymcdot}\ {\isacharparenleft}{\kern0pt}\isactrlbold n{\isasymlbrace}\isactrlbold v\isactrlsub {\isadigit{0}}{\isasymrbrace}{\isacharparenright}{\kern0pt}\ \isactrlbold {\isasymcdot}\ \isaconst{cpFst}\ {\isacharparenleft}{\kern0pt}\isaconst{trmPredR}\ {\isacharparenleft}{\kern0pt}\isaconst{cpSnd}\ {\isacharparenleft}{\kern0pt}\isaconst{cpSnd}\ {\isacharparenleft}{\kern0pt}\isaconst{cpSnd}\ {\isacharparenleft}{\kern0pt}\isaconst{cpFst}\ {\isacharparenleft}{\kern0pt}\isaconst{trmPredR}\ {\isacharparenleft}{\kern0pt}\isaconst{cpSnd}\ {\isacharparenleft}{\kern0pt}\isaconst{cpSnd}\ {\isacharparenleft}{\kern0pt}\isaconst{cpSnd}\ {\isacharparenleft}{\kern0pt}\isaconst{cpFst}\ {\isacharparenleft}{\kern0pt}\isaconst{trmPredR}\ {\isacharparenleft}{\kern0pt}\isaconst{cpSnd}\ {\isacharparenleft}{\kern0pt}\isaconst{cpSnd}\ {\isacharparenleft}{\kern0pt}\isaconst{cpSnd}\ {\isacharparenleft}{\kern0pt}\isaconst{cpFst}\ {\isacharparenleft}{\kern0pt}\isaconst{trmPredR}\ {\isacharparenleft}{\kern0pt}\isaconst{cpSnd}\ {\isacharparenleft}{\kern0pt}\isaconst{cpSnd}\ {\isacharparenleft}{\kern0pt}\isaconst{cpSnd}\ {\isacharparenleft}{\kern0pt}\isaconst{cpSnd}\ {\isacharparenleft}{\kern0pt}\isaconst{trmPredR}\ {\isacharparenleft}{\kern0pt}\isaconst{cmp}\ \isaconst{opt{\isacharunderscore}{\kern0pt}hd{\isacharunderscore}{\kern0pt}encIdx}\ \isactrlbold {\isasymcdot}\ \isaconst{lstDrop}\ {\isacharparenleft}{\kern0pt}\isaconst{cpSnd}\ \isavar{k}{\isacharparenright}{\kern0pt}\ \isavar{zA}\ \isactrlbold {\isasymcdot}\ \isaconst{lstDrop}\ {\isacharparenleft}{\kern0pt}\isaconst{cpSnd}\ \isavar{k}{\isacharparenright}{\kern0pt}\ \isavar{zA}{\isacharparenright}{\kern0pt}{\isacharparenright}{\kern0pt}{\isacharparenright}{\kern0pt}{\isacharparenright}{\kern0pt}{\isacharparenright}{\kern0pt}{\isacharparenright}{\kern0pt}{\isacharparenright}{\kern0pt}{\isacharparenright}{\kern0pt}{\isacharparenright}{\kern0pt}{\isacharparenright}{\kern0pt}{\isacharparenright}{\kern0pt}{\isacharparenright}{\kern0pt}{\isacharparenright}{\kern0pt}{\isacharparenright}{\kern0pt}{\isacharparenright}{\kern0pt}{\isacharparenright}{\kern0pt}{\isacharparenright}{\kern0pt}{\isacharparenright}{\kern0pt}{\isacharparenright}{\kern0pt}{\isacharparenright}{\kern0pt}{\isacharparenright}{\kern0pt}{\isacharparenright}{\kern0pt}{\isacharparenright}{\kern0pt}{\isacharparenright}{\kern0pt}{\isacharparenright}{\kern0pt}{\isacharparenright}{\kern0pt}{\isacharparenright}{\kern0pt}{\isacharparenright}{\kern0pt}{\isacharparenright}{\kern0pt}{\isacharparenright}{\kern0pt}{\isacharparenright}{\kern0pt}{\isacharparenright}{\kern0pt}{\isacharparenright}{\kern0pt}{\isacharparenright}{\kern0pt}}%
}%
\SNIP{SIGA-Paper-Statements:thm:c3-clo-E-0}{%
\isakeywordONE{thm}\isamarkupfalse%
\ c{\isadigit{3}}{\isacharunderscore}{\kern0pt}clo{\isacharunderscore}{\kern0pt}E%
\isanewline%
}%
\SNIP{SIGA-Paper-Statements:thm:c3-clo-E-1}{%
\isa{{\isasymlbrakk}{\isasymAnd}\isabound{c}{\isachardot}{\kern0pt}\ \isaconst{bsub}\ \isabound{c}\ \isavar{S{\isadigit{0}}L}\ {\isacharequal}{\kern0pt}\ \isavar{S{\isadigit{0}}{\isachardot}{\kern0pt}{\isadigit{0}}}\ \isabound{c}{\isacharsemicolon}{\kern0pt}\ \isavar{{\isasymGamma}}\ {\isasymturnstile}\ \isaconst{c{\isadigit{3}}Clo}\ \isavar{Q}\ \isavar{PHI}\ \isavar{S{\isadigit{0}}L}{\isacharsemicolon}{\kern0pt}\ \isavar{{\isasymGamma}}\ {\isasymturnstile}\ \isavar{c}\ \isactrlbold N{\isacharsemicolon}{\kern0pt}\ \isavar{{\isasymGamma}}\ {\isasymturnstile}\ \isaconst{trV}\ {\isacharparenleft}{\kern0pt}\isaconst{iSubM}\ {\isacharparenleft}{\kern0pt}\isaconst{updSubM}\ {\isacharparenleft}{\kern0pt}\isavar{S{\isadigit{0}}{\isachardot}{\kern0pt}{\isadigit{0}}}\ \isavar{c}{\isacharparenright}{\kern0pt}\ {\isacharparenleft}{\kern0pt}\isactrlbold n\isaconst{Suc}\ {\isadigit{0}}{\isacharparenright}{\kern0pt}\ \isavar{Q}{\isacharparenright}{\kern0pt}\ \isavar{PHI}{\isacharparenright}{\kern0pt}\ {\isacharparenleft}{\kern0pt}\isactrlbold n\isaconst{Suc}\ {\isadigit{0}}{\isacharparenright}{\kern0pt}{\isasymrbrakk}\ {\isasymLongrightarrow}\ \isavar{{\isasymGamma}}\ {\isasymturnstile}\ \isaconst{trV}\ {\isacharparenleft}{\kern0pt}\isaconst{mkAppS}\ \isavar{Q}\ {\isacharparenleft}{\kern0pt}\isaconst{trNumC}\ \isavar{c}{\isacharparenright}{\kern0pt}{\isacharparenright}{\kern0pt}\ {\isacharparenleft}{\kern0pt}\isactrlbold n\isaconst{Suc}\ {\isadigit{0}}{\isacharparenright}{\kern0pt}}%
}%
\SNIP{SIGA-Paper-Statements:thm:c3-gfix-arm-0}{%
\isakeywordONE{thm}\isamarkupfalse%
\ c{\isadigit{3}}{\isacharunderscore}{\kern0pt}gfix{\isacharunderscore}{\kern0pt}arm%
\isanewline%
}%
\SNIP{SIGA-Paper-Statements:thm:c3-gfix-arm-1}{%
\isa{{\isasymlbrakk}\isaconst{wfcW}\ {\isacharparenleft}{\kern0pt}\isaconst{wftx}\ \isafree{E}{\isacharparenright}{\kern0pt}\ \isavar{{\isasymDelta}}{\isacharsemicolon}{\kern0pt}\ \isavar{{\isasymDelta}}\ {\isasymturnstile}\ \isavar{k}\ \isactrlbold N{\isacharsemicolon}{\kern0pt}\ \isavar{{\isasymDelta}}\ {\isasymturnstile}\ \isaconst{cmp}\ \isaconst{chkGfixIdx}\ \isactrlbold {\isasymcdot}\ \isaconst{cpPair}\ {\isacharparenleft}{\kern0pt}\isaconst{cpSnd}\ \isavar{k}{\isacharparenright}{\kern0pt}\ {\isacharparenleft}{\kern0pt}\isaconst{cpFst}\ {\isacharparenleft}{\kern0pt}\isaconst{cpFst}\ \isavar{k}{\isacharparenright}{\kern0pt}{\isacharparenright}{\kern0pt}\ \isactrlbold {\isasymcdot}\ \isaconst{cpSnd}\ {\isacharparenleft}{\kern0pt}\isaconst{cpFst}\ \isavar{k}{\isacharparenright}{\kern0pt}\ \isactrlbold {\isasymnoteq}\ \isactrlbold {\isadigit{0}}{\isacharsemicolon}{\kern0pt}\ \isavar{{\isasymDelta}}\ {\isasymturnstile}\ \isaconst{c{\isadigit{3}}AllT}\ {\isacharparenleft}{\kern0pt}\isaconst{cpSnd}\ \isavar{k}{\isacharparenright}{\kern0pt}{\isacharsemicolon}{\kern0pt}\ \isavar{{\isasymDelta}}\ {\isasymturnstile}\ \isaconst{cmp}\ {\isacharparenleft}{\kern0pt}\isaconst{validChkD}\ {\isacharparenleft}{\kern0pt}\isaconst{drvChkIdxG}\ {\isacharparenleft}{\kern0pt}\isaconst{drvChkList}\ {\isacharat}{\kern0pt}\ {\isacharbrackleft}{\kern0pt}\isaconst{chkGfixIdx}{\isacharbrackright}{\kern0pt}{\isacharparenright}{\kern0pt}{\isacharparenright}{\kern0pt}{\isacharparenright}{\kern0pt}\ \isactrlbold {\isasymcdot}\ {\isacharparenleft}{\kern0pt}\isactrlbold S\ \isavar{k}{\isacharparenright}{\kern0pt}\ \isactrlbold {\isasymcdot}\ {\isacharparenleft}{\kern0pt}\isactrlbold S\ \isavar{k}{\isacharparenright}{\kern0pt}\ \isactrlbold {\isacharequal}{\kern0pt}\ \isactrlbold n\isaconst{Suc}\ {\isadigit{0}}{\isacharsemicolon}{\kern0pt}\ \isaconst{wft}\ \isavar{k}{\isasymrbrakk}\ {\isasymLongrightarrow}\ \isavar{{\isasymDelta}}\ {\isasymturnstile}\ \isaconst{c{\isadigit{3}}NdG}\ {\isacharparenleft}{\kern0pt}\isaconst{cpFst}\ \isavar{k}{\isacharparenright}{\kern0pt}\ {\isacharparenleft}{\kern0pt}\isactrlbold S\ \isaconst{cpFst}\ \isavar{k}{\isacharparenright}{\kern0pt}}%
}%
\SNIP{SIGA-Paper-Statements:thm:c3-snd-gfix-0}{%
\isakeywordONE{thm}\isamarkupfalse%
\ c{\isadigit{3}}{\isacharunderscore}{\kern0pt}snd{\isacharunderscore}{\kern0pt}gfix%
\isanewline%
}%
\SNIP{SIGA-Paper-Statements:thm:c3-snd-gfix-1}{%
\isa{\isaconst{c{\isadigit{3}}Snd}\ {\isacharparenleft}{\kern0pt}\isaconst{drvChkIdxG}\ {\isacharparenleft}{\kern0pt}\isaconst{drvChkList}\ {\isacharat}{\kern0pt}\ {\isacharbrackleft}{\kern0pt}\isaconst{chkGfixIdx}{\isacharbrackright}{\kern0pt}{\isacharparenright}{\kern0pt}{\isacharparenright}{\kern0pt}\ \isaconst{chkGfixIdx}}%
}%
\SNIP{SIGA-Paper-Statements:thm:c3-snd-allI-0}{%
\isakeywordONE{thm}\isamarkupfalse%
\ c{\isadigit{3}}{\isacharunderscore}{\kern0pt}snd{\isacharunderscore}{\kern0pt}allI%
\isanewline%
}%
\SNIP{SIGA-Paper-Statements:thm:c3-snd-allI-1}{%
\isa{\isaconst{ndTblWG}\ \isavar{Dt}\ {\isasymLongrightarrow}\ \isaconst{c{\isadigit{3}}Snd}\ \isavar{Dt}\ \isaconst{chkAllIIdx}}%
}%
\SNIP{SIGA-Paper-Statements:thm:c3-natInd-stage-0}{%
\isakeywordONE{thm}\isamarkupfalse%
\ c{\isadigit{3}}{\isacharunderscore}{\kern0pt}natInd{\isacharunderscore}{\kern0pt}stage%
\isanewline%
}%
\SNIP{SIGA-Paper-Statements:thm:c3-natInd-stage-1}{%
\isa{{\isasymlbrakk}\isaconst{wfcW}\ {\isacharparenleft}{\kern0pt}\isaconst{wftx}\ \isafree{E}{\isacharparenright}{\kern0pt}\ \isavar{{\isasymTheta}}{\isacharsemicolon}{\kern0pt}\ \isavar{{\isasymTheta}}\ {\isasymturnstile}\ \isavar{k}\ \isactrlbold N{\isacharsemicolon}{\kern0pt}\ \isavar{{\isasymTheta}}\ {\isasymturnstile}\ \isaconst{c{\isadigit{3}}AllT}\ {\isacharparenleft}{\kern0pt}\isaconst{cpSnd}\ \isavar{k}{\isacharparenright}{\kern0pt}{\isacharsemicolon}{\kern0pt}\ \isavar{{\isasymTheta}}\ {\isasymturnstile}\ \isavar{z}\ \isactrlbold N{\isacharsemicolon}{\kern0pt}\ \isavar{{\isasymTheta}}\ {\isasymturnstile}\ \isaconst{fkiGz}\ \isactrlbold {\isasymcdot}\ \isavar{z}{\isacharsemicolon}{\kern0pt}\ \isavar{{\isasymTheta}}\ {\isasymturnstile}\ \isavar{H}\ \isactrlbold N{\isacharsemicolon}{\kern0pt}\ \isavar{{\isasymTheta}}\ {\isasymturnstile}\ \isaconst{HypT}\ \isaconst{trmTr}\ \isavar{z}\ \isavar{H}{\isacharsemicolon}{\kern0pt}\ \isavar{{\isasymTheta}}\ {\isasymturnstile}\ \isavar{ni}\ \isactrlbold N{\isacharsemicolon}{\kern0pt}\ \isavar{{\isasymTheta}}\ {\isasymturnstile}\ \isavar{nc}\ \isactrlbold N{\isacharsemicolon}{\kern0pt}\ \isavar{{\isasymTheta}}\ {\isasymturnstile}\ \isaconst{iWft}\ \isavar{nc}\ \isactrlbold {\isasymnoteq}\ \isactrlbold {\isadigit{0}}{\isacharsemicolon}{\kern0pt}\ \isavar{{\isasymTheta}}\ {\isasymturnstile}\ \isaconst{iAllLt}\ {\isacharparenleft}{\kern0pt}\isaconst{subIdx}\ {\isacharparenleft}{\kern0pt}\isaconst{numIdx}\ {\isacharparenleft}{\kern0pt}\isaconst{Suc}\ {\isadigit{0}}{\isacharparenright}{\kern0pt}{\isacharparenright}{\kern0pt}\ {\isacharparenleft}{\kern0pt}\isaconst{freeTIdx}\ {\isacharparenleft}{\kern0pt}\isaconst{projXIdx}\ {\isacharparenleft}{\kern0pt}\isaconst{prInit}\ \isaconst{rInitL}{\isacharparenright}{\kern0pt}{\isacharparenright}{\kern0pt}\ {\isacharparenleft}{\kern0pt}\isaconst{nthJdgIdx}\ {\isacharparenleft}{\kern0pt}\isaconst{projYIdx}\ {\isacharparenleft}{\kern0pt}\isaconst{prInit}\ \isaconst{rInitL}{\isacharparenright}{\kern0pt}{\isacharparenright}{\kern0pt}\ {\isacharparenleft}{\kern0pt}\isaconst{prInit}\ \isaconst{rInitR}{\isacharparenright}{\kern0pt}{\isacharparenright}{\kern0pt}{\isacharparenright}{\kern0pt}{\isacharparenright}{\kern0pt}\ {\isacharparenleft}{\kern0pt}\isaconst{cpPair}\ \isavar{ni}\ \isavar{H}{\isacharparenright}{\kern0pt}\ {\isacharparenleft}{\kern0pt}\isaconst{cmp}\ \isaconst{length{\isacharunderscore}{\kern0pt}encIdx}\ \isactrlbold {\isasymcdot}\ \isavar{H}\ \isactrlbold {\isasymcdot}\ \isavar{H}{\isacharparenright}{\kern0pt}\ \isactrlbold {\isasymnoteq}\ \isactrlbold {\isadigit{0}}{\isacharsemicolon}{\kern0pt}\ \isavar{{\isasymTheta}}\ {\isasymturnstile}\ \isaconst{tV}\ \isaconst{trmTr}\ {\isacharparenleft}{\kern0pt}\isaconst{iSubM}\ \isavar{z}\ {\isacharparenleft}{\kern0pt}\isaconst{cmp}\ \isaconst{submPHdIdx}\ \isactrlbold {\isasymcdot}\ \isaconst{cpPair}\ {\isacharparenleft}{\kern0pt}\isactrlbold n{\isasymlbrace}\isactrlbold {\isadigit{0}}{\isasymrbrace}{\isacharparenright}{\kern0pt}\ \isavar{ni}\ \isactrlbold {\isasymcdot}\ \isaconst{cpPair}\ \isactrlbold {\isadigit{0}}\ \isavar{nc}{\isacharparenright}{\kern0pt}{\isacharparenright}{\kern0pt}\ {\isacharparenleft}{\kern0pt}\isactrlbold n\isaconst{Suc}\ {\isadigit{0}}{\isacharparenright}{\kern0pt}{\isacharsemicolon}{\kern0pt}\ \isavar{{\isasymTheta}}\ {\isasymturnstile}\ \isavar{z{\isadigit{2}}{\isachardot}{\kern0pt}{\isadigit{0}}}\ \isactrlbold N{\isacharsemicolon}{\kern0pt}\ \isavar{{\isasymTheta}}\ {\isasymturnstile}\ \isaconst{gapSub}\ {\isacharparenleft}{\kern0pt}\isactrlbold S\ \isavar{z{\isadigit{2}}{\isachardot}{\kern0pt}{\isadigit{0}}}{\isacharparenright}{\kern0pt}\ {\isacharparenleft}{\kern0pt}\isaconst{cmp}\ \isaconst{length{\isacharunderscore}{\kern0pt}encIdx}\ \isactrlbold {\isasymcdot}\ \isaconst{cpSnd}\ \isavar{k}\ \isactrlbold {\isasymcdot}\ \isaconst{cpSnd}\ \isavar{k}{\isacharparenright}{\kern0pt}\ \isactrlbold {\isacharequal}{\kern0pt}\ \isactrlbold {\isadigit{0}}{\isacharsemicolon}{\kern0pt}\ \isavar{{\isasymTheta}}\ {\isasymturnstile}\ \isaconst{cpFst}\ {\isacharparenleft}{\kern0pt}\isaconst{trmPredR}\ {\isacharparenleft}{\kern0pt}\isaconst{cmp}\ \isaconst{opt{\isacharunderscore}{\kern0pt}hd{\isacharunderscore}{\kern0pt}encIdx}\ \isactrlbold {\isasymcdot}\ \isaconst{lstDrop}\ {\isacharparenleft}{\kern0pt}\isaconst{cpSnd}\ \isavar{k}{\isacharparenright}{\kern0pt}\ \isavar{z{\isadigit{2}}{\isachardot}{\kern0pt}{\isadigit{0}}}\ \isactrlbold {\isasymcdot}\ \isaconst{lstDrop}\ {\isacharparenleft}{\kern0pt}\isaconst{cpSnd}\ \isavar{k}{\isacharparenright}{\kern0pt}\ \isavar{z{\isadigit{2}}{\isachardot}{\kern0pt}{\isadigit{0}}}{\isacharparenright}{\kern0pt}{\isacharparenright}{\kern0pt}\ \isactrlbold {\isacharequal}{\kern0pt}\ \isaconst{cmp}\ \isaconst{fsetNormHdIdx}\ \isactrlbold {\isasymcdot}\ {\isacharparenleft}{\kern0pt}\isaconst{cmp}\ \isaconst{consHdIdx}\ \isactrlbold {\isasymcdot}\ {\isacharparenleft}{\kern0pt}\isactrlbold S\ \isaconst{mkEqS}\ {\isacharparenleft}{\kern0pt}\isaconst{cpPair}\ \isactrlbold {\isadigit{0}}\ \isavar{ni}{\isacharparenright}{\kern0pt}\ {\isacharparenleft}{\kern0pt}\isaconst{cpPair}\ \isactrlbold {\isadigit{0}}\ \isavar{ni}{\isacharparenright}{\kern0pt}{\isacharparenright}{\kern0pt}\ \isactrlbold {\isasymcdot}\ {\isacharparenleft}{\kern0pt}\isaconst{cmp}\ \isaconst{fsetNormHdIdx}\ \isactrlbold {\isasymcdot}\ {\isacharparenleft}{\kern0pt}\isaconst{cmp}\ \isaconst{consHdIdx}\ \isactrlbold {\isasymcdot}\ {\isacharparenleft}{\kern0pt}\isactrlbold S\ \isavar{nc}{\isacharparenright}{\kern0pt}\ \isactrlbold {\isasymcdot}\ \isavar{H}{\isacharparenright}{\kern0pt}\ \isactrlbold {\isasymcdot}\ {\isacharparenleft}{\kern0pt}\isaconst{cmp}\ \isaconst{consHdIdx}\ \isactrlbold {\isasymcdot}\ {\isacharparenleft}{\kern0pt}\isactrlbold S\ \isavar{nc}{\isacharparenright}{\kern0pt}\ \isactrlbold {\isasymcdot}\ \isavar{H}{\isacharparenright}{\kern0pt}{\isacharparenright}{\kern0pt}{\isacharparenright}{\kern0pt}\ \isactrlbold {\isasymcdot}\ {\isacharparenleft}{\kern0pt}\isaconst{cmp}\ \isaconst{consHdIdx}\ \isactrlbold {\isasymcdot}\ {\isacharparenleft}{\kern0pt}\isactrlbold S\ \isaconst{mkEqS}\ {\isacharparenleft}{\kern0pt}\isaconst{cpPair}\ \isactrlbold {\isadigit{0}}\ \isavar{ni}{\isacharparenright}{\kern0pt}\ {\isacharparenleft}{\kern0pt}\isaconst{cpPair}\ \isactrlbold {\isadigit{0}}\ \isavar{ni}{\isacharparenright}{\kern0pt}{\isacharparenright}{\kern0pt}\ \isactrlbold {\isasymcdot}\ {\isacharparenleft}{\kern0pt}\isaconst{cmp}\ \isaconst{fsetNormHdIdx}\ \isactrlbold {\isasymcdot}\ {\isacharparenleft}{\kern0pt}\isaconst{cmp}\ \isaconst{consHdIdx}\ \isactrlbold {\isasymcdot}\ {\isacharparenleft}{\kern0pt}\isactrlbold S\ \isavar{nc}{\isacharparenright}{\kern0pt}\ \isactrlbold {\isasymcdot}\ \isavar{H}{\isacharparenright}{\kern0pt}\ \isactrlbold {\isasymcdot}\ {\isacharparenleft}{\kern0pt}\isaconst{cmp}\ \isaconst{consHdIdx}\ \isactrlbold {\isasymcdot}\ {\isacharparenleft}{\kern0pt}\isactrlbold S\ \isavar{nc}{\isacharparenright}{\kern0pt}\ \isactrlbold {\isasymcdot}\ \isavar{H}{\isacharparenright}{\kern0pt}{\isacharparenright}{\kern0pt}{\isacharparenright}{\kern0pt}{\isacharsemicolon}{\kern0pt}\ \isavar{{\isasymTheta}}\ {\isasymturnstile}\ \isaconst{cpSnd}\ {\isacharparenleft}{\kern0pt}\isaconst{trmPredR}\ {\isacharparenleft}{\kern0pt}\isaconst{cmp}\ \isaconst{opt{\isacharunderscore}{\kern0pt}hd{\isacharunderscore}{\kern0pt}encIdx}\ \isactrlbold {\isasymcdot}\ \isaconst{lstDrop}\ {\isacharparenleft}{\kern0pt}\isaconst{cpSnd}\ \isavar{k}{\isacharparenright}{\kern0pt}\ \isavar{z{\isadigit{2}}{\isachardot}{\kern0pt}{\isadigit{0}}}\ \isactrlbold {\isasymcdot}\ \isaconst{lstDrop}\ {\isacharparenleft}{\kern0pt}\isaconst{cpSnd}\ \isavar{k}{\isacharparenright}{\kern0pt}\ \isavar{z{\isadigit{2}}{\isachardot}{\kern0pt}{\isadigit{0}}}{\isacharparenright}{\kern0pt}{\isacharparenright}{\kern0pt}\ \isactrlbold {\isacharequal}{\kern0pt}\ \isaconst{cmp}\ \isaconst{submPHdIdx}\ \isactrlbold {\isasymcdot}\ \isaconst{cpPair}\ {\isacharparenleft}{\kern0pt}\isaconst{mkSucS}\ {\isacharparenleft}{\kern0pt}\isaconst{cpPair}\ \isactrlbold {\isadigit{0}}\ \isavar{ni}{\isacharparenright}{\kern0pt}{\isacharparenright}{\kern0pt}\ \isavar{ni}\ \isactrlbold {\isasymcdot}\ \isaconst{cpPair}\ \isactrlbold {\isadigit{0}}\ \isavar{nc}{\isacharsemicolon}{\kern0pt}\ \isavar{{\isasymTheta}}\ {\isasymturnstile}\ \isavar{a}\ \isactrlbold N{\isacharsemicolon}{\kern0pt}\ \isavar{{\isasymTheta}}\ {\isasymturnstile}\ \isaconst{cmp}\ \isaconst{allClIdx}\ \isactrlbold {\isasymcdot}\ \isavar{z}\ \isactrlbold {\isasymcdot}\ {\isacharparenleft}{\kern0pt}\isactrlbold S\ \isavar{k}{\isacharparenright}{\kern0pt}\ \isactrlbold {\isasymnoteq}\ \isactrlbold {\isadigit{0}}{\isacharsemicolon}{\kern0pt}\ \isavar{{\isasymTheta}}\ {\isasymturnstile}\ \isaconst{cmp}\ {\isacharparenleft}{\kern0pt}\isaconst{validChkD}\ \isavar{Dt}{\isacharparenright}{\kern0pt}\ \isactrlbold {\isasymcdot}\ {\isacharparenleft}{\kern0pt}\isactrlbold S\ \isavar{k}{\isacharparenright}{\kern0pt}\ \isactrlbold {\isasymcdot}\ {\isacharparenleft}{\kern0pt}\isactrlbold S\ \isavar{k}{\isacharparenright}{\kern0pt}\ \isactrlbold {\isacharequal}{\kern0pt}\ \isactrlbold n\isaconst{Suc}\ {\isadigit{0}}{\isacharsemicolon}{\kern0pt}\ \isaconst{wft}\ \isavar{k}{\isacharsemicolon}{\kern0pt}\ \isaconst{wft}\ \isavar{z}{\isacharsemicolon}{\kern0pt}\ \isaconst{wft}\ \isavar{H}{\isacharsemicolon}{\kern0pt}\ \isaconst{wft}\ \isavar{ni}{\isacharsemicolon}{\kern0pt}\ \isaconst{wft}\ \isavar{nc}{\isacharsemicolon}{\kern0pt}\ \isaconst{wft}\ \isavar{z{\isadigit{2}}{\isachardot}{\kern0pt}{\isadigit{0}}}{\isasymrbrakk}\ {\isasymLongrightarrow}\ \isavar{{\isasymTheta}}\ {\isasymturnstile}\ \isaconst{tV}\ \isaconst{trmTr}\ {\isacharparenleft}{\kern0pt}\isaconst{iSubM}\ {\isacharparenleft}{\kern0pt}\isaconst{updSubM}\ \isavar{z}\ \isavar{ni}\ {\isacharparenleft}{\kern0pt}\isaconst{trNumC}\ \isavar{a}{\isacharparenright}{\kern0pt}{\isacharparenright}{\kern0pt}\ \isavar{nc}{\isacharparenright}{\kern0pt}\ {\isacharparenleft}{\kern0pt}\isactrlbold n\isaconst{Suc}\ {\isadigit{0}}{\isacharparenright}{\kern0pt}}%
}%
\SNIP{SIGA-Paper-Statements:thm:c3-cut-list-0}{%
\isakeywordONE{thm}\isamarkupfalse%
\ c{\isadigit{3}}{\isacharunderscore}{\kern0pt}cut{\isacharunderscore}{\kern0pt}list%
\isanewline%
}%
\SNIP{SIGA-Paper-Statements:thm:c3-cut-list-1}{%
\isa{{\isasymlbrakk}\isaconst{fset{\isacharunderscore}{\kern0pt}of{\isacharunderscore}{\kern0pt}list}\ \isavar{as}\ {\isacharbar}{\kern0pt}{\isasymunion}{\isacharbar}{\kern0pt}\ \isavar{{\isasymGamma}}\ {\isasymturnstile}\ \isavar{c}{\isacharsemicolon}{\kern0pt}\ {\isasymAnd}\isabound{a}{\isachardot}{\kern0pt}\ \isabound{a}\ {\isasymin}\ \isaconst{set}\ \isavar{as}\ {\isasymLongrightarrow}\ \isavar{{\isasymGamma}}\ {\isasymturnstile}\ \isabound{a}{\isasymrbrakk}\ {\isasymLongrightarrow}\ \isavar{{\isasymGamma}}\ {\isasymturnstile}\ \isavar{c}}%
}%
\SNIP{SIGA-Paper-Statements:thm:c3-viaL-0}{%
\isakeywordONE{thm}\isamarkupfalse%
\ c{\isadigit{3}}{\isacharunderscore}{\kern0pt}viaL%
\isanewline%
}%
\SNIP{SIGA-Paper-Statements:thm:c3-viaL-1}{%
\isa{{\isasymlbrakk}\isaconst{entails}\ {\isacharparenleft}{\kern0pt}\isaconst{fset{\isacharunderscore}{\kern0pt}of{\isacharunderscore}{\kern0pt}list}\ \isavar{as}{\isacharparenright}{\kern0pt}\ \isavar{c}{\isacharsemicolon}{\kern0pt}\ \isaconst{list{\isacharunderscore}{\kern0pt}all}\ {\isacharparenleft}{\kern0pt}{\isacharparenleft}{\kern0pt}{\isasymturnstile}{\isacharparenright}{\kern0pt}\ \isavar{{\isasymGamma}}{\isacharparenright}{\kern0pt}\ \isavar{as}{\isasymrbrakk}\ {\isasymLongrightarrow}\ \isavar{{\isasymGamma}}\ {\isasymturnstile}\ \isavar{c}}%
}%
\SNIP{SIGA-Paper-Statements:thm:c3-viaG-0}{%
\isakeywordONE{thm}\isamarkupfalse%
\ c{\isadigit{3}}{\isacharunderscore}{\kern0pt}viaG%
\isanewline%
}%
\SNIP{SIGA-Paper-Statements:thm:c3-viaG-1}{%
\isa{{\isasymlbrakk}\isaconst{fset{\isacharunderscore}{\kern0pt}of{\isacharunderscore}{\kern0pt}list}\ \isavar{as}\ {\isasymVdash}\ \isavar{c}{\isacharsemicolon}{\kern0pt}\ {\isasymAnd}\isabound{a}{\isachardot}{\kern0pt}\ \isabound{a}\ {\isasymin}\ \isaconst{set}\ \isavar{as}\ {\isasymLongrightarrow}\ \isavar{{\isasymGamma}}\ {\isasymturnstile}\ \isabound{a}{\isasymrbrakk}\ {\isasymLongrightarrow}\ \isavar{{\isasymGamma}}\ {\isasymturnstile}\ \isavar{c}}%
}%
\SNIP{SIGA-Paper-Statements:context:rga+49-0}{%
\isakeywordONE{context}\isamarkupfalse%
\ rga%
}%
\SNIP{SIGA-Paper-Statements:thm:c3-T-0}{%
\isakeywordONE{thm}\isamarkupfalse%
\ c{\isadigit{3}}{\isacharunderscore}{\kern0pt}T%
\isanewline%
}%
\SNIP{SIGA-Paper-Statements:thm:c3-T-1}{%
\isa{\isaconst{c{\isadigit{3}}{\isacharunderscore}{\kern0pt}ex}\ \isaconst{sri{\isacharunderscore}{\kern0pt}nlt}\ \isaconst{sri{\isacharunderscore}{\kern0pt}nR}\ {\isacharbraceleft}{\kern0pt}{\isadigit{1}}{\isadigit{0}}{\isacharcomma}{\kern0pt}\ {\isadigit{1}}{\isadigit{1}}{\isacharbraceright}{\kern0pt}\ \isaconst{c{\isadigit{3}}{\isacharunderscore}{\kern0pt}ar}\ {\isacharparenleft}{\kern0pt}{\isasymlambda}{\isacharunderscore}{\kern0pt}{\isachardot}{\kern0pt}\ {\isadigit{0}}{\isacharparenright}{\kern0pt}\ \isaconst{c{\isadigit{3}}{\isacharunderscore}{\kern0pt}ante}\ {\isadigit{1}}{\isadigit{0}}\ {\isadigit{1}}{\isadigit{1}}}%
}%
\SNIP{SIGA-Paper-Statements:thm:c3-tab-0}{%
\isakeywordONE{thm}\isamarkupfalse%
\ c{\isadigit{3}}{\isacharunderscore}{\kern0pt}tab%
\isanewline%
}%
\SNIP{SIGA-Paper-Statements:thm:c3-tab-1}{%
\isa{\isaconst{sri{\isacharunderscore}{\kern0pt}ord}\ \isavar{sR}\ {\isasymLongrightarrow}\ \isaconst{sri{\isacharunderscore}{\kern0pt}tab}\ \isavar{slt}\ \isavar{sR}\ {\isacharbraceleft}{\kern0pt}{\isadigit{1}}{\isadigit{0}}{\isacharcomma}{\kern0pt}\ {\isadigit{1}}{\isadigit{1}}{\isacharbraceright}{\kern0pt}\ \isaconst{c{\isadigit{3}}{\isacharunderscore}{\kern0pt}ar}\ {\isacharparenleft}{\kern0pt}{\isasymlambda}{\isacharunderscore}{\kern0pt}{\isachardot}{\kern0pt}\ {\isadigit{0}}{\isacharparenright}{\kern0pt}\ \isaconst{c{\isadigit{3}}{\isacharunderscore}{\kern0pt}ante}}%
}%
\SNIP{SIGA-Paper-Statements:thm:c3-inst-ConIGA-0}{%
\isakeywordONE{thm}\isamarkupfalse%
\ c{\isadigit{3}}{\isacharunderscore}{\kern0pt}inst{\isacharunderscore}{\kern0pt}ConIGA%
\isanewline%
}%
\SNIP{SIGA-Paper-Statements:thm:c3-inst-ConIGA-1}{%
\isa{\isaconst{prf{\isacharunderscore}{\kern0pt}derives{\isachardot}{\kern0pt}proves}\ \isaconst{gi{\isachardot}{\kern0pt}derives}\ \isavar{P}\ {\isasymemptyset}\ {\isacharparenleft}{\kern0pt}\isactrlbold {\isadigit{0}}\ \isactrlbold {\isacharequal}{\kern0pt}\ \isactrlbold n\isaconst{Suc}\ {\isadigit{0}}{\isacharparenright}{\kern0pt}\ {\isasymLongrightarrow}\ \isaconst{ConIGA}\ {\isasymtriangleright}\ {\isasymemptyset}\ {\isasymturnstile}\ \isactrlbold {\isadigit{0}}\ \isactrlbold {\isacharequal}{\kern0pt}\ \isactrlbold n\isaconst{Suc}\ {\isadigit{0}}}%
}%
\SNIP{SIGA-Paper-Statements:thm:iChkI-faithful-0}{%
\isakeywordONE{thm}\isamarkupfalse%
\ iChkI{\isacharunderscore}{\kern0pt}faithful%
\isanewline%
}%
\SNIP{SIGA-Paper-Statements:thm:iChkI-faithful-1}{%
\isa{{\isacharparenleft}{\kern0pt}{\isasymemptyset}\ {\isasymturnstile}\ \isaconst{iChkD}\ {\isacharparenleft}{\kern0pt}\isaconst{drvChkIdxG}\ {\isacharparenleft}{\kern0pt}\isaconst{drvChkList}\ {\isacharat}{\kern0pt}\ {\isacharbrackleft}{\kern0pt}\isaconst{chkGfixIdx}{\isacharbrackright}{\kern0pt}{\isacharparenright}{\kern0pt}{\isacharparenright}{\kern0pt}\ {\isacharparenleft}{\kern0pt}\isactrlbold n{\isasymlbrace}\isavar{P}{\isasymrbrace}{\isacharparenright}{\kern0pt}\ {\isacharparenleft}{\kern0pt}\isactrlbold n{\isasymlbrace}\isavar{c}{\isasymrbrace}{\isacharparenright}{\kern0pt}{\isacharparenright}{\kern0pt}\ {\isacharequal}{\kern0pt}\ \isaconst{prf{\isacharunderscore}{\kern0pt}derives{\isachardot}{\kern0pt}proves}\ \isaconst{gi{\isachardot}{\kern0pt}derives}\ \isavar{P}\ {\isasymemptyset}\ \isavar{c}}%
}%
\SNIP{SIGA-Paper-Statements:thm:tblShift-hostLg-0}{%
\isakeywordONE{thm}\isamarkupfalse%
\ tblShift{\isacharunderscore}{\kern0pt}hostLg%
\isanewline%
}%
\SNIP{SIGA-Paper-Statements:thm:tblShift-hostLg-1}{%
\isa{\isaconst{tblShift}\ {\isacharparenleft}{\kern0pt}\isaconst{drvChkIdxG}\ {\isacharparenleft}{\kern0pt}\isaconst{hostL}\ \isavar{Mi}\ \isavar{Ar}\ \isavar{Tm}\ {\isacharparenleft}{\kern0pt}\isaconst{hostLx}\ \isavar{Mi}\ {\isacharparenleft}{\kern0pt}\isaconst{chkGfixXIdx}\ {\isacharparenleft}{\kern0pt}\isaconst{miG}\ \isavar{Mi}{\isacharparenright}{\kern0pt}\ \isavar{Ar}\ {\isacharparenleft}{\kern0pt}\isaconst{wftXdIdx}\ {\isacharparenleft}{\kern0pt}\isaconst{miG}\ \isavar{Mi}{\isacharparenright}{\kern0pt}{\isacharparenright}{\kern0pt}{\isacharparenright}{\kern0pt}{\isacharparenright}{\kern0pt}{\isacharparenright}{\kern0pt}{\isacharparenright}{\kern0pt}}%
}%
\SNIP{SIGA-Paper-Statements:thm:hostL-drv-0}{%
\isakeywordONE{thm}\isamarkupfalse%
\ hostL{\isacharunderscore}{\kern0pt}drv%
\isanewline%
}%
\SNIP{SIGA-Paper-Statements:thm:hostL-drv-1}{%
\isa{\isaconst{set}\ \isaconst{drvChkList}\ {\isasymsubseteq}\ \isaconst{set}\ {\isacharparenleft}{\kern0pt}\isaconst{hostL}\ \isavar{Mi}\ \isavar{Ar}\ \isavar{Tm}\ \isavar{Lx}{\isacharparenright}{\kern0pt}}%
}%
\SNIP{SIGA-Paper-Statements:thm:fcw-tblWG-IGA-0}{%
\isakeywordONE{thm}\isamarkupfalse%
\ fcw{\isacharunderscore}{\kern0pt}tblWG{\isacharunderscore}{\kern0pt}IGA%
\isanewline%
}%
\SNIP{SIGA-Paper-Statements:thm:fcw-tblWG-IGA-1}{%
\isa{\isaconst{ndTblWG}\ {\isacharparenleft}{\kern0pt}\isaconst{drvChkIdxG}\ {\isacharparenleft}{\kern0pt}\isaconst{drvChkList}\ {\isacharat}{\kern0pt}\ {\isacharbrackleft}{\kern0pt}\isaconst{chkGfixIdx}{\isacharbrackright}{\kern0pt}{\isacharparenright}{\kern0pt}{\isacharparenright}{\kern0pt}}%
}%
\SNIP{SIGA-Paper-Statements:thm:G-cut1M-chk-0}{%
\isakeywordONE{thm}\isamarkupfalse%
\ G{\isacharunderscore}{\kern0pt}cut{\isadigit{1}}M{\isacharunderscore}{\kern0pt}chk%
\isanewline%
}%
\SNIP{SIGA-Paper-Statements:thm:G-cut1M-chk-1}{%
\isa{{\isasymlbrakk}{\isasymAnd}\isabound{P}\ \isabound{{\isasymGamma}}\ \isabound{c}{\isachardot}{\kern0pt}\ {\isacharparenleft}{\kern0pt}\isaconst{pr{\isadigit{2}}fi}\ {\isacharparenleft}{\kern0pt}\isaconst{drvChkIdxG}\ \isavar{L}{\isacharparenright}{\kern0pt}\ {\isasymlangle}{\isasymlbrace}\isabound{P}{\isasymrbrace}{\isacharcomma}{\kern0pt}{\isasymlbrace}\isabound{{\isasymGamma}}{\isasymrbrace}{\isasymrangle}\ {\isasymlbrace}\isabound{c}{\isasymrbrace}\ {\isasymnoteq}\ {\isadigit{0}}{\isacharparenright}{\kern0pt}\ {\isacharequal}{\kern0pt}\ \isavar{D}\ \isabound{P}\ \isabound{{\isasymGamma}}\ \isabound{c}{\isacharsemicolon}{\kern0pt}\ \isaconst{tblShift}\ {\isacharparenleft}{\kern0pt}\isaconst{drvChkIdxG}\ \isavar{L}{\isacharparenright}{\kern0pt}{\isacharsemicolon}{\kern0pt}\ \isaconst{chkCutIdx}\ {\isasymin}\ \isaconst{set}\ \isavar{L}{\isacharsemicolon}{\kern0pt}\ \isaconst{prf{\isacharunderscore}{\kern0pt}derives{\isachardot}{\kern0pt}proves}\ \isavar{D}\ \isavar{Q}\ {\isacharparenleft}{\kern0pt}\isavar{A}\ {\isasymtriangleright}\ {\isasymemptyset}{\isacharparenright}{\kern0pt}\ \isavar{B}{\isacharsemicolon}{\kern0pt}\ \isavar{{\isasymGamma}}\ {\isasymturnstile}\ \isavar{a}\ \isactrlbold N{\isacharsemicolon}{\kern0pt}\ \isavar{{\isasymGamma}}\ {\isasymturnstile}\ \isaconst{iChkD}\ {\isacharparenleft}{\kern0pt}\isaconst{drvChkIdxG}\ \isavar{L}{\isacharparenright}{\kern0pt}\ \isavar{a}\ {\isacharparenleft}{\kern0pt}\isactrlbold n{\isasymlbrace}\isavar{A}{\isasymrbrace}{\isacharparenright}{\kern0pt}{\isasymrbrakk}\ {\isasymLongrightarrow}\ \isavar{{\isasymGamma}}\ {\isasymturnstile}\ \isaconst{iChkD}\ {\isacharparenleft}{\kern0pt}\isaconst{drvChkIdxG}\ \isavar{L}{\isacharparenright}{\kern0pt}\ {\isacharparenleft}{\kern0pt}\isaconst{cut{\isadigit{1}}M}\ \isavar{Q}\ \isavar{B}\ \isactrlbold {\isasymcdot}\ \isavar{a}\ \isactrlbold {\isasymcdot}\ \isavar{a}{\isacharparenright}{\kern0pt}\ {\isacharparenleft}{\kern0pt}\isactrlbold n{\isasymlbrace}\isavar{B}{\isasymrbrace}{\isacharparenright}{\kern0pt}}%
}%
\SNIP{SIGA-Paper-Statements:thm:G-goedelE-chk-0}{%
\isakeywordONE{thm}\isamarkupfalse%
\ G{\isacharunderscore}{\kern0pt}goedelE{\isacharunderscore}{\kern0pt}chk%
\isanewline%
}%
\SNIP{SIGA-Paper-Statements:thm:G-goedelE-chk-1}{%
\isa{{\isasymlbrakk}\isaconst{tblShift}\ {\isacharparenleft}{\kern0pt}\isaconst{drvChkIdxG}\ \isavar{L}{\isacharparenright}{\kern0pt}{\isacharsemicolon}{\kern0pt}\ \isaconst{chkNegEIdx}\ {\isasymin}\ \isaconst{set}\ \isavar{L}{\isacharsemicolon}{\kern0pt}\ \isavar{{\isasymGamma}}\ {\isasymturnstile}\ \isavar{a}\ \isactrlbold N{\isacharsemicolon}{\kern0pt}\ \isavar{{\isasymGamma}}\ {\isasymturnstile}\ \isavar{b}\ \isactrlbold N{\isacharsemicolon}{\kern0pt}\ \isavar{{\isasymGamma}}\ {\isasymturnstile}\ \isaconst{iChkD}\ {\isacharparenleft}{\kern0pt}\isaconst{drvChkIdxG}\ \isavar{L}{\isacharparenright}{\kern0pt}\ \isavar{a}\ {\isacharparenleft}{\kern0pt}\isactrlbold n{\isasymlbrace}\isavar{g}{\isasymrbrace}{\isacharparenright}{\kern0pt}{\isacharsemicolon}{\kern0pt}\ \isavar{{\isasymGamma}}\ {\isasymturnstile}\ \isaconst{iChkD}\ {\isacharparenleft}{\kern0pt}\isaconst{drvChkIdxG}\ \isavar{L}{\isacharparenright}{\kern0pt}\ \isavar{b}\ {\isacharparenleft}{\kern0pt}\isactrlbold n{\isasymlbrace}\isactrlbold {\isasymnot}\isavar{g}{\isasymrbrace}{\isacharparenright}{\kern0pt}{\isasymrbrakk}\ {\isasymLongrightarrow}\ \isavar{{\isasymGamma}}\ {\isasymturnstile}\ \isaconst{iChkD}\ {\isacharparenleft}{\kern0pt}\isaconst{drvChkIdxG}\ \isavar{L}{\isacharparenright}{\kern0pt}\ {\isacharparenleft}{\kern0pt}\isaconst{goedelE}\ \isactrlbold {\isasymcdot}\ \isavar{a}\ \isactrlbold {\isasymcdot}\ \isavar{b}{\isacharparenright}{\kern0pt}\ \isaconst{cEq{\isadigit{0}}{\isadigit{1}}}}%
}%
\SNIP{SIGA-Paper-Statements:thm:chkG-iChkD-d3SigmaAt-0}{%
\isakeywordONE{thm}\isamarkupfalse%
\ chkG{\isacharunderscore}{\kern0pt}iChkD{\isacharunderscore}{\kern0pt}d{\isadigit{3}}SigmaAt%
\isanewline%
}%
\SNIP{SIGA-Paper-Statements:thm:chkG-iChkD-d3SigmaAt-1}{%
\isa{{\isasymlbrakk}\isaconst{set}\ \isaconst{drvChkList}\ {\isasymsubseteq}\ \isaconst{set}\ \isavar{L}{\isacharsemicolon}{\kern0pt}\ \isaconst{d{\isadigit{3}}Src}\ \isavar{S}\ \isavar{SI}\ \isavar{sc}{\isacharsemicolon}{\kern0pt}\ \isavar{{\isasymGamma}}\ {\isasymturnstile}\ \isavar{v}\ \isactrlbold N{\isacharsemicolon}{\kern0pt}\ \isavar{{\isasymGamma}}\ {\isasymturnstile}\ \isaconst{iChkD}\ {\isacharparenleft}{\kern0pt}\isaconst{drvChkIdxG}\ \isavar{L}{\isacharparenright}{\kern0pt}\ \isavar{v}\ \isavar{S}{\isasymrbrakk}\ {\isasymLongrightarrow}\ \isavar{{\isasymGamma}}\ {\isasymturnstile}\ \isaconst{iChkD}\ {\isacharparenleft}{\kern0pt}\isaconst{drvChkIdxG}\ \isavar{L}{\isacharparenright}{\kern0pt}\ {\isacharparenleft}{\kern0pt}\isaconst{d{\isadigit{3}}SigmaAtD}\ {\isacharparenleft}{\kern0pt}\isaconst{drvChkIdxG}\ \isavar{L}{\isacharparenright}{\kern0pt}\ \isavar{S}\ \isavar{SI}\ \isavar{sc}\ \isactrlbold {\isasymcdot}\ \isavar{v}{\isacharparenright}{\kern0pt}\ {\isacharparenleft}{\kern0pt}\isactrlbold n{\isasymlbrace}\isactrlbold {\isasymnot}\isactrlbold A\ \isactrlbold {\isasymcdot}\ \isaconst{prvFD}\ {\isacharparenleft}{\kern0pt}\isaconst{drvChkIdxG}\ \isavar{L}{\isacharparenright}{\kern0pt}\ \isavar{S}{\isasymrbrace}{\isacharparenright}{\kern0pt}}%
}%
\SNIP{SIGA-Paper-Statements:thm:chkG-iChkD-proves-sf-0}{%
\isakeywordONE{thm}\isamarkupfalse%
\ chkG{\isacharunderscore}{\kern0pt}iChkD{\isacharunderscore}{\kern0pt}proves{\isacharunderscore}{\kern0pt}sf%
\isanewline%
}%
\SNIP{SIGA-Paper-Statements:thm:chkG-iChkD-proves-sf-1}{%
\isa{{\isasymlbrakk}{\isasymAnd}\isabound{P}\ \isabound{{\isasymGamma}}\ \isabound{c}{\isachardot}{\kern0pt}\ {\isacharparenleft}{\kern0pt}\isaconst{pr{\isadigit{2}}fi}\ \isavar{Dt}\ {\isasymlangle}{\isasymlbrace}\isabound{P}{\isasymrbrace}{\isacharcomma}{\kern0pt}{\isasymlbrace}\isabound{{\isasymGamma}}{\isasymrbrace}{\isasymrangle}\ {\isasymlbrace}\isabound{c}{\isasymrbrace}\ {\isasymnoteq}\ {\isadigit{0}}{\isacharparenright}{\kern0pt}\ {\isacharequal}{\kern0pt}\ \isavar{D}\ \isabound{P}\ \isabound{{\isasymGamma}}\ \isabound{c}{\isacharsemicolon}{\kern0pt}\ \isaconst{prf{\isacharunderscore}{\kern0pt}derives{\isachardot}{\kern0pt}proves}\ \isavar{D}\ \isavar{P}\ {\isasymemptyset}\ \isavar{c}{\isasymrbrakk}\ {\isasymLongrightarrow}\ \isavar{{\isasymGamma}}\ {\isasymturnstile}\ \isaconst{iChkD}\ \isavar{Dt}\ {\isacharparenleft}{\kern0pt}\isactrlbold n{\isasymlbrace}\isavar{P}{\isasymrbrace}{\isacharparenright}{\kern0pt}\ {\isacharparenleft}{\kern0pt}\isactrlbold n{\isasymlbrace}\isavar{c}{\isasymrbrace}{\isacharparenright}{\kern0pt}}%
}%
\SNIP{SIGA-Paper-Statements:context:sri-tab-re+6-0}{%
\isakeywordONE{context}\isamarkupfalse%
\ sri{\isacharunderscore}{\kern0pt}tab{\isacharunderscore}{\kern0pt}re%
}%
\SNIP{SIGA-Paper-Statements:thm:c3x-hostLg-faithful-0}{%
\isakeywordONE{thm}\isamarkupfalse%
\ c{\isadigit{3}}x{\isacharunderscore}{\kern0pt}hostLg{\isacharunderscore}{\kern0pt}faithful%
\isanewline%
}%
\SNIP{SIGA-Paper-Statements:thm:c3x-hostLg-faithful-1}{%
\isa{\isaconst{c{\isadigit{3}}x{\isacharunderscore}{\kern0pt}ix}\ \isafree{slt}\ \isafree{sR}\ \isafree{E}\ \isafree{ar}\ \isafree{lv}\ \isafree{ante}\ \isavar{Mi}\ \isavar{Ar}\ \isavar{Tm}\ {\isasymLongrightarrow}\ {\isacharparenleft}{\kern0pt}{\isasymemptyset}\ {\isasymturnstile}\ \isaconst{iChkD}\ {\isacharparenleft}{\kern0pt}\isaconst{drvChkIdxG}\ {\isacharparenleft}{\kern0pt}\isaconst{hostL}\ \isavar{Mi}\ \isavar{Ar}\ \isavar{Tm}\ {\isacharparenleft}{\kern0pt}\isaconst{hostLx}\ \isavar{Mi}\ {\isacharparenleft}{\kern0pt}\isaconst{chkGfixXIdx}\ {\isacharparenleft}{\kern0pt}\isaconst{miG}\ \isavar{Mi}{\isacharparenright}{\kern0pt}\ \isavar{Ar}\ {\isacharparenleft}{\kern0pt}\isaconst{wftXdIdx}\ {\isacharparenleft}{\kern0pt}\isaconst{miG}\ \isavar{Mi}{\isacharparenright}{\kern0pt}{\isacharparenright}{\kern0pt}{\isacharparenright}{\kern0pt}{\isacharparenright}{\kern0pt}{\isacharparenright}{\kern0pt}{\isacharparenright}{\kern0pt}\ {\isacharparenleft}{\kern0pt}\isactrlbold n{\isasymlbrace}\isavar{P}{\isasymrbrace}{\isacharparenright}{\kern0pt}\ {\isacharparenleft}{\kern0pt}\isactrlbold n{\isasymlbrace}\isavar{c}{\isasymrbrace}{\isacharparenright}{\kern0pt}{\isacharparenright}{\kern0pt}\ {\isacharequal}{\kern0pt}\ \isaconst{prf{\isacharunderscore}{\kern0pt}derives{\isachardot}{\kern0pt}proves}\ {\isacharparenleft}{\kern0pt}\isaconst{sri{\isacharunderscore}{\kern0pt}host{\isachardot}{\kern0pt}sri{\isacharunderscore}{\kern0pt}derives}\ \isafree{E}\ \isafree{ar}\ \isafree{ante}\ \isaconst{sgf{\isacharunderscore}{\kern0pt}gfix}\ {\isacharparenleft}{\kern0pt}{\isasymlambda}{\isacharunderscore}{\kern0pt}\ {\isacharunderscore}{\kern0pt}{\isachardot}{\kern0pt}\ {\isacharbrackleft}{\kern0pt}{\isacharbrackright}{\kern0pt}{\isacharparenright}{\kern0pt}{\isacharparenright}{\kern0pt}\ \isavar{P}\ {\isasymemptyset}\ \isavar{c}}%
}%
\SNIP{SIGA-Paper-Statements:thm:c3x-hostLg-fires-iff-0}{%
\isakeywordONE{thm}\isamarkupfalse%
\ c{\isadigit{3}}x{\isacharunderscore}{\kern0pt}hostLg{\isacharunderscore}{\kern0pt}fires{\isacharunderscore}{\kern0pt}iff%
\isanewline%
}%
\SNIP{SIGA-Paper-Statements:thm:c3x-hostLg-fires-iff-1}{%
\isa{\isaconst{c{\isadigit{3}}x{\isacharunderscore}{\kern0pt}ix}\ \isafree{slt}\ \isafree{sR}\ \isafree{E}\ \isafree{ar}\ \isafree{lv}\ \isafree{ante}\ \isavar{Mi}\ \isavar{Ar}\ \isavar{Tm}\ {\isasymLongrightarrow}\ {\isacharparenleft}{\kern0pt}\isaconst{pr{\isadigit{2}}fi}\ {\isacharparenleft}{\kern0pt}\isaconst{drvChkIdxG}\ {\isacharparenleft}{\kern0pt}\isaconst{hostL}\ \isavar{Mi}\ \isavar{Ar}\ \isavar{Tm}\ {\isacharparenleft}{\kern0pt}\isaconst{hostLx}\ \isavar{Mi}\ {\isacharparenleft}{\kern0pt}\isaconst{chkGfixXIdx}\ {\isacharparenleft}{\kern0pt}\isaconst{miG}\ \isavar{Mi}{\isacharparenright}{\kern0pt}\ \isavar{Ar}\ {\isacharparenleft}{\kern0pt}\isaconst{wftXdIdx}\ {\isacharparenleft}{\kern0pt}\isaconst{miG}\ \isavar{Mi}{\isacharparenright}{\kern0pt}{\isacharparenright}{\kern0pt}{\isacharparenright}{\kern0pt}{\isacharparenright}{\kern0pt}{\isacharparenright}{\kern0pt}{\isacharparenright}{\kern0pt}\ {\isasymlangle}{\isasymlbrace}\isavar{P}{\isasymrbrace}{\isacharcomma}{\kern0pt}{\isasymlbrace}\isavar{{\isasymGamma}}{\isasymrbrace}{\isasymrangle}\ {\isasymlbrace}\isavar{c}{\isasymrbrace}\ {\isasymnoteq}\ {\isadigit{0}}{\isacharparenright}{\kern0pt}\ {\isacharequal}{\kern0pt}\ \isaconst{sri{\isacharunderscore}{\kern0pt}host{\isachardot}{\kern0pt}sri{\isacharunderscore}{\kern0pt}derives}\ \isafree{E}\ \isafree{ar}\ \isafree{ante}\ \isaconst{sgf{\isacharunderscore}{\kern0pt}gfix}\ {\isacharparenleft}{\kern0pt}{\isasymlambda}{\isacharunderscore}{\kern0pt}\ {\isacharunderscore}{\kern0pt}{\isachardot}{\kern0pt}\ {\isacharbrackleft}{\kern0pt}{\isacharbrackright}{\kern0pt}{\isacharparenright}{\kern0pt}\ \isavar{P}\ \isavar{{\isasymGamma}}\ \isavar{c}}%
}%
\SNIP{SIGA-Paper-Statements:thm:c3x-hostLg-LX-0}{%
\isakeywordONE{thm}\isamarkupfalse%
\ c{\isadigit{3}}x{\isacharunderscore}{\kern0pt}hostLg{\isacharunderscore}{\kern0pt}LX%
\isanewline%
}%
\SNIP{SIGA-Paper-Statements:thm:c3x-hostLg-LX-1}{%
\isa{\isaconst{c{\isadigit{3}}x{\isacharunderscore}{\kern0pt}ix}\ \isafree{slt}\ \isafree{sR}\ \isafree{E}\ \isafree{ar}\ \isafree{lv}\ \isafree{ante}\ \isavar{Mi}\ \isavar{Ar}\ \isavar{Tm}\ {\isasymLongrightarrow}\ {\isacharparenleft}{\kern0pt}{\isasymexists}\isabound{F}{\isasymin}\isaconst{set}\ {\isacharparenleft}{\kern0pt}\isaconst{hostLx}\ \isavar{Mi}\ {\isacharparenleft}{\kern0pt}\isaconst{chkGfixXIdx}\ {\isacharparenleft}{\kern0pt}\isaconst{miG}\ \isavar{Mi}{\isacharparenright}{\kern0pt}\ \isavar{Ar}\ {\isacharparenleft}{\kern0pt}\isaconst{wftXdIdx}\ {\isacharparenleft}{\kern0pt}\isaconst{miG}\ \isavar{Mi}{\isacharparenright}{\kern0pt}{\isacharparenright}{\kern0pt}{\isacharparenright}{\kern0pt}{\isacharparenright}{\kern0pt}{\isachardot}{\kern0pt}\ \isaconst{pr{\isadigit{2}}fi}\ \isabound{F}\ {\isasymlangle}{\isasymlbrace}\isavar{P}{\isasymrbrace}{\isacharcomma}{\kern0pt}{\isasymlbrace}\isavar{{\isasymGamma}}{\isasymrbrace}{\isasymrangle}\ {\isasymlbrace}\isavar{c}{\isasymrbrace}\ {\isasymnoteq}\ {\isadigit{0}}{\isacharparenright}{\kern0pt}\ {\isacharequal}{\kern0pt}\ \isaconst{c{\isadigit{3}}x{\isacharunderscore}{\kern0pt}resid}\ \isavar{P}\ \isavar{{\isasymGamma}}\ \isavar{c}}%
}%
\SNIP{SIGA-Paper-Statements:thm:c3x-hostLx-faithful-0}{%
\isakeywordONE{thm}\isamarkupfalse%
\ c{\isadigit{3}}x{\isacharunderscore}{\kern0pt}hostLx{\isacharunderscore}{\kern0pt}faithful%
\isanewline%
}%
\SNIP{SIGA-Paper-Statements:thm:c3x-hostLx-faithful-1}{%
\isa{{\isasymlbrakk}\isaconst{c{\isadigit{3}}x{\isacharunderscore}{\kern0pt}ix}\ \isafree{slt}\ \isafree{sR}\ \isafree{E}\ \isafree{ar}\ \isafree{lv}\ \isafree{ante}\ \isavar{Mi}\ \isavar{Ar}\ \isavar{Tm}{\isacharsemicolon}{\kern0pt}\ {\isasymAnd}\isabound{P}\ \isabound{{\isasymGamma}}\ \isabound{c}{\isachardot}{\kern0pt}\ {\isacharparenleft}{\kern0pt}\isaconst{pr{\isadigit{2}}fi}\ \isavar{Fg}\ {\isasymlangle}{\isasymlbrace}\isabound{P}{\isasymrbrace}{\isacharcomma}{\kern0pt}{\isasymlbrace}\isabound{{\isasymGamma}}{\isasymrbrace}{\isasymrangle}\ {\isasymlbrace}\isabound{c}{\isasymrbrace}\ {\isasymnoteq}\ {\isadigit{0}}{\isacharparenright}{\kern0pt}\ {\isacharequal}{\kern0pt}\ \isaconst{sgf{\isacharunderscore}{\kern0pt}gfix}\ \isabound{P}\ \isabound{{\isasymGamma}}\ \isabound{c}{\isasymrbrakk}\ {\isasymLongrightarrow}\ {\isacharparenleft}{\kern0pt}{\isasymemptyset}\ {\isasymturnstile}\ \isaconst{iChkD}\ {\isacharparenleft}{\kern0pt}\isaconst{drvChkIdxG}\ {\isacharparenleft}{\kern0pt}\isaconst{hostL}\ \isavar{Mi}\ \isavar{Ar}\ \isavar{Tm}\ {\isacharparenleft}{\kern0pt}\isaconst{hostLx}\ \isavar{Mi}\ \isavar{Fg}{\isacharparenright}{\kern0pt}{\isacharparenright}{\kern0pt}{\isacharparenright}{\kern0pt}\ {\isacharparenleft}{\kern0pt}\isactrlbold n{\isasymlbrace}\isavar{P}{\isasymrbrace}{\isacharparenright}{\kern0pt}\ {\isacharparenleft}{\kern0pt}\isactrlbold n{\isasymlbrace}\isavar{c}{\isasymrbrace}{\isacharparenright}{\kern0pt}{\isacharparenright}{\kern0pt}\ {\isacharequal}{\kern0pt}\ \isaconst{prf{\isacharunderscore}{\kern0pt}derives{\isachardot}{\kern0pt}proves}\ {\isacharparenleft}{\kern0pt}\isaconst{sri{\isacharunderscore}{\kern0pt}host{\isachardot}{\kern0pt}sri{\isacharunderscore}{\kern0pt}derives}\ \isafree{E}\ \isafree{ar}\ \isafree{ante}\ \isaconst{sgf{\isacharunderscore}{\kern0pt}gfix}\ {\isacharparenleft}{\kern0pt}{\isasymlambda}{\isacharunderscore}{\kern0pt}\ {\isacharunderscore}{\kern0pt}{\isachardot}{\kern0pt}\ {\isacharbrackleft}{\kern0pt}{\isacharbrackright}{\kern0pt}{\isacharparenright}{\kern0pt}{\isacharparenright}{\kern0pt}\ \isavar{P}\ {\isasymemptyset}\ \isavar{c}}%
}%
\SNIP{SIGA-Paper-Statements:thm:hg2-host-g2t-0}{%
\isakeywordONE{thm}\isamarkupfalse%
\ hg{\isadigit{2}}{\isacharunderscore}{\kern0pt}host{\isacharunderscore}{\kern0pt}g{\isadigit{2}}t%
\isanewline%
}%
\SNIP{SIGA-Paper-Statements:thm:hg2-host-g2t-1}{%
\isa{\isaconst{c{\isadigit{3}}x{\isacharunderscore}{\kern0pt}ix}\ \isafree{slt}\ \isafree{sR}\ \isafree{E}\ \isafree{ar}\ \isafree{lv}\ \isafree{ante}\ \isavar{Mi}\ \isavar{Ar}\ \isavar{Tm}\ {\isasymLongrightarrow}\ \isaconst{g{\isadigit{2}}t}\ {\isacharparenleft}{\kern0pt}\isaconst{hostL}\ \isavar{Mi}\ \isavar{Ar}\ \isavar{Tm}\ {\isacharparenleft}{\kern0pt}\isaconst{hostLx}\ \isavar{Mi}\ {\isacharparenleft}{\kern0pt}\isaconst{chkGfixXIdx}\ {\isacharparenleft}{\kern0pt}\isaconst{miG}\ \isavar{Mi}{\isacharparenright}{\kern0pt}\ \isavar{Ar}\ {\isacharparenleft}{\kern0pt}\isaconst{wftXdIdx}\ {\isacharparenleft}{\kern0pt}\isaconst{miG}\ \isavar{Mi}{\isacharparenright}{\kern0pt}{\isacharparenright}{\kern0pt}{\isacharparenright}{\kern0pt}{\isacharparenright}{\kern0pt}{\isacharparenright}{\kern0pt}\ {\isacharparenleft}{\kern0pt}\isaconst{sri{\isacharunderscore}{\kern0pt}host{\isachardot}{\kern0pt}sri{\isacharunderscore}{\kern0pt}derives}\ \isafree{E}\ \isafree{ar}\ \isafree{ante}\ \isaconst{sgf{\isacharunderscore}{\kern0pt}gfix}\ {\isacharparenleft}{\kern0pt}{\isasymlambda}{\isacharunderscore}{\kern0pt}\ {\isacharunderscore}{\kern0pt}{\isachardot}{\kern0pt}\ {\isacharbrackleft}{\kern0pt}{\isacharbrackright}{\kern0pt}{\isacharparenright}{\kern0pt}{\isacharparenright}{\kern0pt}\ {\isacharparenleft}{\kern0pt}{\isasymlambda}\isabound{{\isasymGamma}}{\isachardot}{\kern0pt}\ \isaconst{sri{\isacharunderscore}{\kern0pt}host{\isachardot}{\kern0pt}sgv{\isacharunderscore}{\kern0pt}entR}\ \isafree{E}\ \isafree{ar}\ \isafree{ante}\ \isaconst{sgf{\isacharunderscore}{\kern0pt}gfix}\ {\isacharparenleft}{\kern0pt}{\isasymlambda}{\isacharunderscore}{\kern0pt}\ {\isacharunderscore}{\kern0pt}{\isachardot}{\kern0pt}\ {\isacharbrackleft}{\kern0pt}{\isacharbrackright}{\kern0pt}{\isacharparenright}{\kern0pt}\ {\isacharparenleft}{\kern0pt}\isaconst{ffilter}\ \isaconst{wft}\ \isabound{{\isasymGamma}}{\isacharparenright}{\kern0pt}{\isacharparenright}{\kern0pt}}%
}%
\SNIP{SIGA-Paper-Statements:thm:hg2-goedel2-internal-host-0}{%
\isakeywordONE{thm}\isamarkupfalse%
\ hg{\isadigit{2}}{\isacharunderscore}{\kern0pt}goedel{\isadigit{2}}{\isacharunderscore}{\kern0pt}internal{\isacharunderscore}{\kern0pt}host%
\isanewline%
}%
\SNIP{SIGA-Paper-Statements:thm:hg2-goedel2-internal-host-1}{%
\isa{\isaconst{c{\isadigit{3}}x{\isacharunderscore}{\kern0pt}ix}\ \isafree{slt}\ \isafree{sR}\ \isafree{E}\ \isafree{ar}\ \isafree{lv}\ \isafree{ante}\ \isavar{Mi}\ \isavar{Ar}\ \isavar{Tm}\ {\isasymLongrightarrow}\ \isaconst{prf{\isacharunderscore}{\kern0pt}derives{\isachardot}{\kern0pt}entails}\ {\isacharparenleft}{\kern0pt}\isaconst{sri{\isacharunderscore}{\kern0pt}host{\isachardot}{\kern0pt}sri{\isacharunderscore}{\kern0pt}derives}\ \isafree{E}\ \isafree{ar}\ \isafree{ante}\ \isaconst{sgf{\isacharunderscore}{\kern0pt}gfix}\ {\isacharparenleft}{\kern0pt}{\isasymlambda}{\isacharunderscore}{\kern0pt}\ {\isacharunderscore}{\kern0pt}{\isachardot}{\kern0pt}\ {\isacharbrackleft}{\kern0pt}{\isacharbrackright}{\kern0pt}{\isacharparenright}{\kern0pt}{\isacharparenright}{\kern0pt}\ {\isacharparenleft}{\kern0pt}\isactrlbold A\ \isactrlbold {\isasymcdot}\ {\isacharparenleft}{\kern0pt}\isactrlbold {\isasymlambda}{\isacharparenleft}{\kern0pt}\isactrlbold {\isasymnot}\isaconst{iChkD}\ {\isacharparenleft}{\kern0pt}\isaconst{drvChkIdxG}\ {\isacharparenleft}{\kern0pt}\isaconst{hostL}\ \isavar{Mi}\ \isavar{Ar}\ \isavar{Tm}\ {\isacharparenleft}{\kern0pt}\isaconst{hostLx}\ \isavar{Mi}\ {\isacharparenleft}{\kern0pt}\isaconst{chkGfixXIdx}\ {\isacharparenleft}{\kern0pt}\isaconst{miG}\ \isavar{Mi}{\isacharparenright}{\kern0pt}\ \isavar{Ar}\ {\isacharparenleft}{\kern0pt}\isaconst{wftXdIdx}\ {\isacharparenleft}{\kern0pt}\isaconst{miG}\ \isavar{Mi}{\isacharparenright}{\kern0pt}{\isacharparenright}{\kern0pt}{\isacharparenright}{\kern0pt}{\isacharparenright}{\kern0pt}{\isacharparenright}{\kern0pt}{\isacharparenright}{\kern0pt}\ \isactrlbold v\isactrlsub {\isadigit{0}}\ \isaconst{cEq{\isadigit{0}}{\isadigit{1}}}{\isacharparenright}{\kern0pt}{\isacharparenright}{\kern0pt}\ {\isasymtriangleright}\ {\isasymemptyset}{\isacharparenright}{\kern0pt}\ {\isacharparenleft}{\kern0pt}\isactrlbold {\isasymnot}\isactrlbold {\isasymnot}\isactrlbold A\ \isactrlbold {\isasymcdot}\ {\isacharparenleft}{\kern0pt}\isactrlbold {\isasymlambda}{\isacharparenleft}{\kern0pt}\isactrlbold {\isasymnot}\isaconst{iChkD}\ {\isacharparenleft}{\kern0pt}\isaconst{drvChkIdxG}\ {\isacharparenleft}{\kern0pt}\isaconst{hostL}\ \isavar{Mi}\ \isavar{Ar}\ \isavar{Tm}\ {\isacharparenleft}{\kern0pt}\isaconst{hostLx}\ \isavar{Mi}\ {\isacharparenleft}{\kern0pt}\isaconst{chkGfixXIdx}\ {\isacharparenleft}{\kern0pt}\isaconst{miG}\ \isavar{Mi}{\isacharparenright}{\kern0pt}\ \isavar{Ar}\ {\isacharparenleft}{\kern0pt}\isaconst{wftXdIdx}\ {\isacharparenleft}{\kern0pt}\isaconst{miG}\ \isavar{Mi}{\isacharparenright}{\kern0pt}{\isacharparenright}{\kern0pt}{\isacharparenright}{\kern0pt}{\isacharparenright}{\kern0pt}{\isacharparenright}{\kern0pt}{\isacharparenright}{\kern0pt}\ \isactrlbold v\isactrlsub {\isadigit{0}}\ {\isacharparenleft}{\kern0pt}{\isasymupharpoonleft}{\isacharparenleft}{\kern0pt}\isactrlbold n{\isasymlbrace}\isactrlbold A\ \isactrlbold {\isasymcdot}\ {\isacharparenleft}{\kern0pt}\isactrlbold {\isasymlambda}{\isacharparenleft}{\kern0pt}\isactrlbold {\isasymnot}\isaconst{iChkD}\ {\isacharparenleft}{\kern0pt}\isaconst{drvChkIdxG}\ {\isacharparenleft}{\kern0pt}\isaconst{hostL}\ \isavar{Mi}\ \isavar{Ar}\ \isavar{Tm}\ {\isacharparenleft}{\kern0pt}\isaconst{hostLx}\ \isavar{Mi}\ {\isacharparenleft}{\kern0pt}\isaconst{chkGfixXIdx}\ {\isacharparenleft}{\kern0pt}\isaconst{miG}\ \isavar{Mi}{\isacharparenright}{\kern0pt}\ \isavar{Ar}\ {\isacharparenleft}{\kern0pt}\isaconst{wftXdIdx}\ {\isacharparenleft}{\kern0pt}\isaconst{miG}\ \isavar{Mi}{\isacharparenright}{\kern0pt}{\isacharparenright}{\kern0pt}{\isacharparenright}{\kern0pt}{\isacharparenright}{\kern0pt}{\isacharparenright}{\kern0pt}{\isacharparenright}{\kern0pt}\ \isactrlbold v\isactrlsub {\isadigit{0}}\ \isaconst{cEq{\isadigit{0}}{\isadigit{1}}}{\isacharparenright}{\kern0pt}{\isacharparenright}{\kern0pt}{\isasymrbrace}{\isacharparenright}{\kern0pt}{\isacharparenright}{\kern0pt}{\isacharparenright}{\kern0pt}{\isacharparenright}{\kern0pt}{\isacharparenright}{\kern0pt}}%
}%
\SNIP{SIGA-Paper-Statements:thm:hg2-goedel2-sentence-host-0}{%
\isakeywordONE{thm}\isamarkupfalse%
\ hg{\isadigit{2}}{\isacharunderscore}{\kern0pt}goedel{\isadigit{2}}{\isacharunderscore}{\kern0pt}sentence{\isacharunderscore}{\kern0pt}host%
\isanewline%
}%
\SNIP{SIGA-Paper-Statements:thm:hg2-goedel2-sentence-host-1}{%
\isa{\isaconst{c{\isadigit{3}}x{\isacharunderscore}{\kern0pt}ix}\ \isafree{slt}\ \isafree{sR}\ \isafree{E}\ \isafree{ar}\ \isafree{lv}\ \isafree{ante}\ \isavar{Mi}\ \isavar{Ar}\ \isavar{Tm}\ {\isasymLongrightarrow}\ \isaconst{prf{\isacharunderscore}{\kern0pt}derives{\isachardot}{\kern0pt}entails}\ {\isacharparenleft}{\kern0pt}\isaconst{sri{\isacharunderscore}{\kern0pt}host{\isachardot}{\kern0pt}sri{\isacharunderscore}{\kern0pt}derives}\ \isafree{E}\ \isafree{ar}\ \isafree{ante}\ \isaconst{sgf{\isacharunderscore}{\kern0pt}gfix}\ {\isacharparenleft}{\kern0pt}{\isasymlambda}{\isacharunderscore}{\kern0pt}\ {\isacharunderscore}{\kern0pt}{\isachardot}{\kern0pt}\ {\isacharbrackleft}{\kern0pt}{\isacharbrackright}{\kern0pt}{\isacharparenright}{\kern0pt}{\isacharparenright}{\kern0pt}\ {\isasymemptyset}\ {\isacharparenleft}{\kern0pt}\isactrlbold A\ \isactrlbold {\isasymcdot}\ {\isacharparenleft}{\kern0pt}\isactrlbold {\isasymlambda}{\isacharparenleft}{\kern0pt}\isaconst{iChkD}\ {\isacharparenleft}{\kern0pt}\isaconst{drvChkIdxG}\ {\isacharparenleft}{\kern0pt}\isaconst{hostL}\ \isavar{Mi}\ \isavar{Ar}\ \isavar{Tm}\ {\isacharparenleft}{\kern0pt}\isaconst{hostLx}\ \isavar{Mi}\ {\isacharparenleft}{\kern0pt}\isaconst{chkGfixXIdx}\ {\isacharparenleft}{\kern0pt}\isaconst{miG}\ \isavar{Mi}{\isacharparenright}{\kern0pt}\ \isavar{Ar}\ {\isacharparenleft}{\kern0pt}\isaconst{wftXdIdx}\ {\isacharparenleft}{\kern0pt}\isaconst{miG}\ \isavar{Mi}{\isacharparenright}{\kern0pt}{\isacharparenright}{\kern0pt}{\isacharparenright}{\kern0pt}{\isacharparenright}{\kern0pt}{\isacharparenright}{\kern0pt}{\isacharparenright}{\kern0pt}\ \isactrlbold v\isactrlsub {\isadigit{0}}\ {\isacharparenleft}{\kern0pt}\isactrlbold n{\isasymlbrace}\isactrlbold A\ \isactrlbold {\isasymcdot}\ {\isacharparenleft}{\kern0pt}\isactrlbold {\isasymlambda}{\isacharparenleft}{\kern0pt}\isactrlbold {\isasymnot}\isaconst{iChkD}\ {\isacharparenleft}{\kern0pt}\isaconst{drvChkIdxG}\ {\isacharparenleft}{\kern0pt}\isaconst{hostL}\ \isavar{Mi}\ \isavar{Ar}\ \isavar{Tm}\ {\isacharparenleft}{\kern0pt}\isaconst{hostLx}\ \isavar{Mi}\ {\isacharparenleft}{\kern0pt}\isaconst{chkGfixXIdx}\ {\isacharparenleft}{\kern0pt}\isaconst{miG}\ \isavar{Mi}{\isacharparenright}{\kern0pt}\ \isavar{Ar}\ {\isacharparenleft}{\kern0pt}\isaconst{wftXdIdx}\ {\isacharparenleft}{\kern0pt}\isaconst{miG}\ \isavar{Mi}{\isacharparenright}{\kern0pt}{\isacharparenright}{\kern0pt}{\isacharparenright}{\kern0pt}{\isacharparenright}{\kern0pt}{\isacharparenright}{\kern0pt}{\isacharparenright}{\kern0pt}\ \isactrlbold v\isactrlsub {\isadigit{0}}\ \isaconst{cEq{\isadigit{0}}{\isadigit{1}}}{\isacharparenright}{\kern0pt}{\isacharparenright}{\kern0pt}{\isasymrbrace}{\isacharparenright}{\kern0pt}\ \isactrlbold {\isasymlongrightarrow}\ \isactrlbold {\isasymnot}\isactrlbold A\ \isactrlbold {\isasymcdot}\ {\isacharparenleft}{\kern0pt}\isactrlbold {\isasymlambda}{\isacharparenleft}{\kern0pt}\isactrlbold {\isasymnot}\isaconst{iChkD}\ {\isacharparenleft}{\kern0pt}\isaconst{drvChkIdxG}\ {\isacharparenleft}{\kern0pt}\isaconst{hostL}\ \isavar{Mi}\ \isavar{Ar}\ \isavar{Tm}\ {\isacharparenleft}{\kern0pt}\isaconst{hostLx}\ \isavar{Mi}\ {\isacharparenleft}{\kern0pt}\isaconst{chkGfixXIdx}\ {\isacharparenleft}{\kern0pt}\isaconst{miG}\ \isavar{Mi}{\isacharparenright}{\kern0pt}\ \isavar{Ar}\ {\isacharparenleft}{\kern0pt}\isaconst{wftXdIdx}\ {\isacharparenleft}{\kern0pt}\isaconst{miG}\ \isavar{Mi}{\isacharparenright}{\kern0pt}{\isacharparenright}{\kern0pt}{\isacharparenright}{\kern0pt}{\isacharparenright}{\kern0pt}{\isacharparenright}{\kern0pt}{\isacharparenright}{\kern0pt}\ \isactrlbold v\isactrlsub {\isadigit{0}}\ \isaconst{cEq{\isadigit{0}}{\isadigit{1}}}{\isacharparenright}{\kern0pt}{\isacharparenright}{\kern0pt}{\isacharparenright}{\kern0pt}{\isacharparenright}{\kern0pt}{\isacharparenright}{\kern0pt}}%
}%
\SNIP{SIGA-Paper-Statements:context:c3x-ix-0}{%
\isakeywordONE{context}\isamarkupfalse%
\ c{\isadigit{3}}x{\isacharunderscore}{\kern0pt}ix%
}%
\SNIP{SIGA-Paper-Statements:thm:c3x-gfixH-GX-0}{%
\isakeywordONE{thm}\isamarkupfalse%
\ c{\isadigit{3}}x{\isacharunderscore}{\kern0pt}gfixH{\isacharunderscore}{\kern0pt}GX%
\isanewline%
}%
\SNIP{SIGA-Paper-Statements:thm:c3x-gfixH-GX-1}{%
\isa{{\isacharparenleft}{\kern0pt}\isaconst{pr{\isadigit{2}}fi}\ {\isacharparenleft}{\kern0pt}\isaconst{chkGfixXIdx}\ {\isacharparenleft}{\kern0pt}\isaconst{miG}\ \isafree{Mi}{\isacharparenright}{\kern0pt}\ \isafree{Ar}\ {\isacharparenleft}{\kern0pt}\isaconst{wftXdIdx}\ {\isacharparenleft}{\kern0pt}\isaconst{miG}\ \isafree{Mi}{\isacharparenright}{\kern0pt}{\isacharparenright}{\kern0pt}{\isacharparenright}{\kern0pt}\ {\isasymlangle}{\isasymlbrace}\isavar{P}{\isasymrbrace}{\isacharcomma}{\kern0pt}{\isasymlbrace}\isavar{{\isasymGamma}}{\isasymrbrace}{\isasymrangle}\ {\isasymlbrace}\isavar{c}{\isasymrbrace}\ {\isasymnoteq}\ {\isadigit{0}}{\isacharparenright}{\kern0pt}\ {\isacharequal}{\kern0pt}\ \isaconst{sgf{\isacharunderscore}{\kern0pt}gfix}\ \isavar{P}\ \isavar{{\isasymGamma}}\ \isavar{c}}%
}%
\SNIP{SIGA-Paper-Statements:context:sri-host+12-0}{%
\isakeywordONE{context}\isamarkupfalse%
\ sri{\isacharunderscore}{\kern0pt}host%
}%
\SNIP{SIGA-Paper-Statements:thm:hg2-filt-strip-0}{%
\isakeywordONE{thm}\isamarkupfalse%
\ hg{\isadigit{2}}{\isacharunderscore}{\kern0pt}filt{\isacharunderscore}{\kern0pt}strip%
\isanewline%
}%
\SNIP{SIGA-Paper-Statements:thm:hg2-filt-strip-1}{%
\isa{\isaconst{gcalc{\isacharunderscore}{\kern0pt}strip}\ {\isacharparenleft}{\kern0pt}{\isasymlambda}\isabound{{\isasymGamma}}{\isachardot}{\kern0pt}\ \isaconst{sgv{\isacharunderscore}{\kern0pt}entR}\ {\isacharparenleft}{\kern0pt}\isaconst{ffilter}\ \isaconst{wft}\ \isabound{{\isasymGamma}}{\isacharparenright}{\kern0pt}{\isacharparenright}{\kern0pt}}%
}%
\SNIP{SIGA-Paper-Statements:thm:hg2-filt-le-0}{%
\isakeywordONE{thm}\isamarkupfalse%
\ hg{\isadigit{2}}{\isacharunderscore}{\kern0pt}filt{\isacharunderscore}{\kern0pt}le%
\isanewline%
}%
\SNIP{SIGA-Paper-Statements:thm:hg2-filt-le-1}{%
\isa{\isaconst{sgv{\isacharunderscore}{\kern0pt}entR}\ {\isacharparenleft}{\kern0pt}\isaconst{ffilter}\ \isaconst{wft}\ \isavar{{\isasymGamma}}{\isacharparenright}{\kern0pt}\ \isavar{c}\ {\isasymLongrightarrow}\ \isavar{{\isasymGamma}}\ {\isasymturnstile}\ \isavar{c}\ {\isasymand}\ \isaconst{wft}\ \isavar{c}}%
}%
\SNIP{SIGA-Paper-Statements:thm:hg2-filt-empty-0}{%
\isakeywordONE{thm}\isamarkupfalse%
\ hg{\isadigit{2}}{\isacharunderscore}{\kern0pt}filt{\isacharunderscore}{\kern0pt}empty%
\isanewline%
}%
\SNIP{SIGA-Paper-Statements:thm:hg2-filt-empty-1}{%
\isa{\isaconst{sgv{\isacharunderscore}{\kern0pt}entR}\ {\isacharparenleft}{\kern0pt}\isaconst{ffilter}\ \isaconst{wft}\ {\isasymemptyset}{\isacharparenright}{\kern0pt}\ \isavar{c}\ {\isacharequal}{\kern0pt}\ {\isacharparenleft}{\kern0pt}{\isasymemptyset}\ {\isasymturnstile}\ \isavar{c}\ {\isasymand}\ \isaconst{wft}\ \isavar{c}{\isacharparenright}{\kern0pt}}%
}%
\SNIP{SIGA-Paper-Statements:thm:hg2-filt-prf-0}{%
\isakeywordONE{thm}\isamarkupfalse%
\ hg{\isadigit{2}}{\isacharunderscore}{\kern0pt}filt{\isacharunderscore}{\kern0pt}prf%
\isanewline%
}%
\SNIP{SIGA-Paper-Statements:thm:hg2-filt-prf-1}{%
\isa{\isaconst{sgv{\isacharunderscore}{\kern0pt}entR}\ {\isacharparenleft}{\kern0pt}\isaconst{ffilter}\ \isaconst{wft}\ \isavar{{\isasymGamma}}{\isacharparenright}{\kern0pt}\ \isavar{c}\ {\isasymLongrightarrow}\ {\isasymexists}\isabound{Q}{\isachardot}{\kern0pt}\ \isabound{Q}\ {\isasymP}{\isasymlbrakk}\isavar{{\isasymGamma}}\ {\isasymturnstile}\ \isavar{c}{\isasymrbrakk}}%
}%
\SNIP{SIGA-Paper-Statements:context:gcalc-0}{%
\isakeywordONE{context}\isamarkupfalse%
\ gcalc%
}%
\SNIP{SIGA-Paper-Statements:thm:hg2-filter-strip-0}{%
\isakeywordONE{thm}\isamarkupfalse%
\ hg{\isadigit{2}}{\isacharunderscore}{\kern0pt}filter{\isacharunderscore}{\kern0pt}strip%
\isanewline%
}%
\SNIP{SIGA-Paper-Statements:thm:hg2-filter-strip-1}{%
\isa{\isaconst{gcalc{\isacharunderscore}{\kern0pt}strip}\ {\isacharparenleft}{\kern0pt}{\isasymlambda}\isabound{{\isasymGamma}}{\isachardot}{\kern0pt}\ {\isacharparenleft}{\kern0pt}{\isasymturnstile}{\isacharparenright}{\kern0pt}\ {\isacharparenleft}{\kern0pt}\isaconst{ffilter}\ \isaconst{wft}\ \isabound{{\isasymGamma}}{\isacharparenright}{\kern0pt}{\isacharparenright}{\kern0pt}}%
}%
\SNIP{SIGA-Paper-Statements:context:g2t+2-0}{%
\isakeywordONE{context}\isamarkupfalse%
\ g{\isadigit{2}}t%
}%
\SNIP{SIGA-Paper-Statements:thm:hg2-syn-0}{%
\isakeywordONE{thm}\isamarkupfalse%
\ hg{\isadigit{2}}{\isacharunderscore}{\kern0pt}syn%
\isanewline%
}%
\SNIP{SIGA-Paper-Statements:thm:hg2-syn-1}{%
\isa{\isaconst{g{\isadigit{2}}{\isacharunderscore}{\kern0pt}syn}\ \isafree{ent}\ \isaconst{hChk}}%
}%
\SNIP{SIGA-Paper-Statements:thm:hg2-acc-0}{%
\isakeywordONE{thm}\isamarkupfalse%
\ hg{\isadigit{2}}{\isacharunderscore}{\kern0pt}acc%
\isanewline%
}%
\SNIP{SIGA-Paper-Statements:thm:hg2-acc-1}{%
\isa{\isaconst{g{\isadigit{2}}{\isacharunderscore}{\kern0pt}acc}\ \isafree{ent}\ \isaconst{hChk}}%
}%
\SNIP{SIGA-Paper-Statements:thm:hg2-ent-axioms-0}{%
\isakeywordONE{thm}\isamarkupfalse%
\ hg{\isadigit{2}}{\isacharunderscore}{\kern0pt}ent{\isacharunderscore}{\kern0pt}axioms%
\isanewline%
}%
\SNIP{SIGA-Paper-Statements:thm:hg2-ent-axioms-1}{%
\isa{\isaconst{g{\isadigit{2}}{\isacharunderscore}{\kern0pt}ent{\isacharunderscore}{\kern0pt}axioms}\ \isafree{ent}\ \isaconst{hChk}}%
}%
\SNIP{SIGA-Paper-Statements:thm:hg2-chk-cut1M-0}{%
\isakeywordONE{thm}\isamarkupfalse%
\ hg{\isadigit{2}}{\isacharunderscore}{\kern0pt}chk{\isacharunderscore}{\kern0pt}cut{\isadigit{1}}M%
\isanewline%
}%
\SNIP{SIGA-Paper-Statements:thm:hg2-chk-cut1M-1}{%
\isa{{\isasymlbrakk}\isaconst{prf{\isacharunderscore}{\kern0pt}derives{\isachardot}{\kern0pt}proves}\ \isafree{D}\ \isavar{Q}\ {\isacharparenleft}{\kern0pt}\isavar{A}\ {\isasymtriangleright}\ {\isasymemptyset}{\isacharparenright}{\kern0pt}\ \isavar{B}{\isacharsemicolon}{\kern0pt}\ \isavar{{\isasymGamma}}\ {\isasymturnstile}\ \isavar{u}\ \isactrlbold N{\isacharsemicolon}{\kern0pt}\ \isavar{{\isasymGamma}}\ {\isasymturnstile}\ \isaconst{hChk}\ \isavar{u}\ {\isacharparenleft}{\kern0pt}\isactrlbold n{\isasymlbrace}\isavar{A}{\isasymrbrace}{\isacharparenright}{\kern0pt}{\isasymrbrakk}\ {\isasymLongrightarrow}\ \isavar{{\isasymGamma}}\ {\isasymturnstile}\ \isaconst{hChk}\ {\isacharparenleft}{\kern0pt}\isaconst{cut{\isadigit{1}}M}\ \isavar{Q}\ \isavar{B}\ \isactrlbold {\isasymcdot}\ \isavar{u}\ \isactrlbold {\isasymcdot}\ \isavar{u}{\isacharparenright}{\kern0pt}\ {\isacharparenleft}{\kern0pt}\isactrlbold n{\isasymlbrace}\isavar{B}{\isasymrbrace}{\isacharparenright}{\kern0pt}}%
}%
\SNIP{SIGA-Paper-Statements:thm:hg2-chk-d3-0}{%
\isakeywordONE{thm}\isamarkupfalse%
\ hg{\isadigit{2}}{\isacharunderscore}{\kern0pt}chk{\isacharunderscore}{\kern0pt}d{\isadigit{3}}%
\isanewline%
}%
\SNIP{SIGA-Paper-Statements:thm:hg2-chk-d3-1}{%
\isa{{\isasymlbrakk}\isaconst{d{\isadigit{3}}Src}\ \isavar{Sx}\ \isavar{SI}\ \isavar{sc}{\isacharsemicolon}{\kern0pt}\ \isavar{{\isasymGamma}}\ {\isasymturnstile}\ \isavar{v}\ \isactrlbold N{\isacharsemicolon}{\kern0pt}\ \isavar{{\isasymGamma}}\ {\isasymturnstile}\ \isaconst{hChk}\ \isavar{v}\ \isavar{Sx}{\isasymrbrakk}\ {\isasymLongrightarrow}\ \isavar{{\isasymGamma}}\ {\isasymturnstile}\ \isaconst{hChk}\ {\isacharparenleft}{\kern0pt}\isaconst{d{\isadigit{3}}SigmaAtD}\ {\isacharparenleft}{\kern0pt}\isaconst{drvChkIdxG}\ \isafree{L}{\isacharparenright}{\kern0pt}\ \isavar{Sx}\ \isavar{SI}\ \isavar{sc}\ \isactrlbold {\isasymcdot}\ \isavar{v}{\isacharparenright}{\kern0pt}\ {\isacharparenleft}{\kern0pt}\isactrlbold n{\isasymlbrace}\isactrlbold {\isasymnot}\isactrlbold A\ \isactrlbold {\isasymcdot}\ \isaconst{prvFD}\ {\isacharparenleft}{\kern0pt}\isaconst{drvChkIdxG}\ \isafree{L}{\isacharparenright}{\kern0pt}\ \isavar{Sx}{\isasymrbrace}{\isacharparenright}{\kern0pt}}%
}%
\SNIP{SIGA-Paper-Statements:thm:hg2-chk-goedelE-0}{%
\isakeywordONE{thm}\isamarkupfalse%
\ hg{\isadigit{2}}{\isacharunderscore}{\kern0pt}chk{\isacharunderscore}{\kern0pt}goedelE%
\isanewline%
}%
\SNIP{SIGA-Paper-Statements:thm:hg2-chk-goedelE-1}{%
\isa{{\isasymlbrakk}\isavar{{\isasymGamma}}\ {\isasymturnstile}\ \isavar{u}\ \isactrlbold N{\isacharsemicolon}{\kern0pt}\ \isavar{{\isasymGamma}}\ {\isasymturnstile}\ \isavar{v}\ \isactrlbold N{\isacharsemicolon}{\kern0pt}\ \isavar{{\isasymGamma}}\ {\isasymturnstile}\ \isaconst{hChk}\ \isavar{u}\ {\isacharparenleft}{\kern0pt}\isactrlbold n{\isasymlbrace}\isavar{g}{\isasymrbrace}{\isacharparenright}{\kern0pt}{\isacharsemicolon}{\kern0pt}\ \isavar{{\isasymGamma}}\ {\isasymturnstile}\ \isaconst{hChk}\ \isavar{v}\ {\isacharparenleft}{\kern0pt}\isactrlbold n{\isasymlbrace}\isactrlbold {\isasymnot}\isavar{g}{\isasymrbrace}{\isacharparenright}{\kern0pt}{\isasymrbrakk}\ {\isasymLongrightarrow}\ \isavar{{\isasymGamma}}\ {\isasymturnstile}\ \isaconst{hChk}\ {\isacharparenleft}{\kern0pt}\isaconst{goedelE}\ \isactrlbold {\isasymcdot}\ \isavar{u}\ \isactrlbold {\isasymcdot}\ \isavar{v}{\isacharparenright}{\kern0pt}\ \isaconst{cEq{\isadigit{0}}{\isadigit{1}}}}%
}%
\SNIP{SIGA-Paper-Statements:thm:hg2-chk-proves-sf-0}{%
\isakeywordONE{thm}\isamarkupfalse%
\ hg{\isadigit{2}}{\isacharunderscore}{\kern0pt}chk{\isacharunderscore}{\kern0pt}proves{\isacharunderscore}{\kern0pt}sf%
\isanewline%
}%
\SNIP{SIGA-Paper-Statements:thm:hg2-chk-proves-sf-1}{%
\isa{\isaconst{prf{\isacharunderscore}{\kern0pt}derives{\isachardot}{\kern0pt}proves}\ \isafree{D}\ \isavar{P}\ {\isasymemptyset}\ \isavar{c}\ {\isasymLongrightarrow}\ \isavar{{\isasymGamma}}\ {\isasymturnstile}\ \isaconst{hChk}\ {\isacharparenleft}{\kern0pt}\isactrlbold n{\isasymlbrace}\isavar{P}{\isasymrbrace}{\isacharparenright}{\kern0pt}\ {\isacharparenleft}{\kern0pt}\isactrlbold n{\isasymlbrace}\isavar{c}{\isasymrbrace}{\isacharparenright}{\kern0pt}}%
}%
\SNIP{SIGA-Paper-Statements:thm:hg2-chk-dec-0}{%
\isakeywordONE{thm}\isamarkupfalse%
\ hg{\isadigit{2}}{\isacharunderscore}{\kern0pt}chk{\isacharunderscore}{\kern0pt}dec%
\isanewline%
}%
\SNIP{SIGA-Paper-Statements:thm:hg2-chk-dec-1}{%
\isa{{\isasymlbrakk}\isafree{ent}\ \isavar{{\isasymGamma}}\ {\isacharparenleft}{\kern0pt}\isavar{p}\ \isactrlbold N{\isacharparenright}{\kern0pt}{\isacharsemicolon}{\kern0pt}\ \isafree{ent}\ \isavar{{\isasymGamma}}\ {\isacharparenleft}{\kern0pt}\isavar{c}\ \isactrlbold N{\isacharparenright}{\kern0pt}{\isasymrbrakk}\ {\isasymLongrightarrow}\ \isafree{ent}\ \isavar{{\isasymGamma}}\ {\isacharparenleft}{\kern0pt}\isaconst{hChk}\ \isavar{p}\ \isavar{c}\ \isactrlbold B{\isacharparenright}{\kern0pt}}%
}%
\SNIP{SIGA-Paper-Statements:context:g2-con-0}{%
\isakeywordONE{context}\isamarkupfalse%
\ g{\isadigit{2}}{\isacharunderscore}{\kern0pt}con%
}%
\SNIP{SIGA-Paper-Statements:thm:goedel2-textbook-0}{%
\isakeywordONE{thm}\isamarkupfalse%
\ goedel{\isadigit{2}}{\isacharunderscore}{\kern0pt}textbook%
\isanewline%
}%
\SNIP{SIGA-Paper-Statements:thm:goedel2-textbook-1}{%
\isa{{\isasymnot}\ {\isasymemptyset}\ {\isasymturnstile}\ \isaconst{ConT}}%
}%
\SNIP{SIGA-Paper-Statements:thm:goedel1-0}{%
\isakeywordONE{thm}\isamarkupfalse%
\ goedel{\isadigit{1}}%
\isanewline%
}%
\SNIP{SIGA-Paper-Statements:thm:goedel1-1}{%
\isa{{\isasymnot}\ {\isasymemptyset}\ {\isasymturnstile}\ \isaconst{goedelGT}}%
}%
\SNIP{SIGA-Paper-Statements:context:g2-acc-0}{%
\isakeywordONE{context}\isamarkupfalse%
\ g{\isadigit{2}}{\isacharunderscore}{\kern0pt}acc%
}%
\SNIP{SIGA-Paper-Statements:thm:goedelGT-refutes-0}{%
\isakeywordONE{thm}\isamarkupfalse%
\ goedelGT{\isacharunderscore}{\kern0pt}refutes%
\isanewline%
}%
\SNIP{SIGA-Paper-Statements:thm:goedelGT-refutes-1}{%
\isa{{\isasymemptyset}\ {\isasymturnstile}\ \isaconst{goedelGT}\ {\isasymLongrightarrow}\ {\isasymemptyset}\ {\isasymturnstile}\ \isactrlbold {\isadigit{0}}\ \isactrlbold {\isacharequal}{\kern0pt}\ \isactrlbold n{\isadigit{1}}}%
}%
\SNIP{SIGA-Paper-Statements:context:g2-ent-0}{%
\isakeywordONE{context}\isamarkupfalse%
\ g{\isadigit{2}}{\isacharunderscore}{\kern0pt}ent%
}%
\SNIP{SIGA-Paper-Statements:thm:not-goedelGT-not-con-ent-0}{%
\isakeywordONE{thm}\isamarkupfalse%
\ not{\isacharunderscore}{\kern0pt}goedelGT{\isacharunderscore}{\kern0pt}not{\isacharunderscore}{\kern0pt}con{\isacharunderscore}{\kern0pt}ent%
\isanewline%
}%
\SNIP{SIGA-Paper-Statements:thm:not-goedelGT-not-con-ent-1}{%
\isa{\isactrlbold {\isasymnot}\isaconst{goedelGT}\ {\isasymtriangleright}\ \isavar{{\isasymGamma}}\ {\isasymturnstile}\ \isactrlbold {\isasymnot}\isaconst{ConT}}%
}%
\SNIP{SIGA-Paper-Statements:thm:goedelGT-under-ConT-textbook-0}{%
\isakeywordONE{thm}\isamarkupfalse%
\ goedelGT{\isacharunderscore}{\kern0pt}under{\isacharunderscore}{\kern0pt}ConT{\isacharunderscore}{\kern0pt}textbook%
\isanewline%
}%
\SNIP{SIGA-Paper-Statements:thm:goedelGT-under-ConT-textbook-1}{%
\isa{\isaconst{ConT}\ {\isasymtriangleright}\ {\isasymemptyset}\ {\isasymturnstile}\ \isaconst{goedelGT}}%
}%
\SNIP{SIGA-Paper-Statements:thm:ent-necT-0}{%
\isakeywordONE{thm}\isamarkupfalse%
\ ent{\isacharunderscore}{\kern0pt}necT%
\isanewline%
}%
\SNIP{SIGA-Paper-Statements:thm:ent-necT-1}{%
\isa{\isavar{A}\ {\isasymtriangleright}\ {\isasymemptyset}\ {\isasymturnstile}\ \isavar{B}\ {\isasymLongrightarrow}\ \isactrlbold {\isasymnot}\isactrlbold A\ \isactrlbold {\isasymcdot}\ {\isacharparenleft}{\kern0pt}\isactrlbold {\isasymlambda}{\isacharparenleft}{\kern0pt}\isactrlbold {\isasymnot}\isafree{chk}\ \isactrlbold v\isactrlsub {\isadigit{0}}\ {\isacharparenleft}{\kern0pt}{\isasymupharpoonleft}{\isacharparenleft}{\kern0pt}\isactrlbold n{\isasymlbrace}\isavar{A}{\isasymrbrace}{\isacharparenright}{\kern0pt}{\isacharparenright}{\kern0pt}{\isacharparenright}{\kern0pt}{\isacharparenright}{\kern0pt}\ {\isasymtriangleright}\ \isavar{{\isasymGamma}}\ {\isasymturnstile}\ \isactrlbold {\isasymnot}\isactrlbold A\ \isactrlbold {\isasymcdot}\ {\isacharparenleft}{\kern0pt}\isactrlbold {\isasymlambda}{\isacharparenleft}{\kern0pt}\isactrlbold {\isasymnot}\isafree{chk}\ \isactrlbold v\isactrlsub {\isadigit{0}}\ {\isacharparenleft}{\kern0pt}{\isasymupharpoonleft}{\isacharparenleft}{\kern0pt}\isactrlbold n{\isasymlbrace}\isavar{B}{\isasymrbrace}{\isacharparenright}{\kern0pt}{\isacharparenright}{\kern0pt}{\isacharparenright}{\kern0pt}{\isacharparenright}{\kern0pt}}%
}%
\SNIP{SIGA-Paper-Statements:thm:D3-entT-0}{%
\isakeywordONE{thm}\isamarkupfalse%
\ D{\isadigit{3}}{\isacharunderscore}{\kern0pt}entT%
\isanewline%
}%
\SNIP{SIGA-Paper-Statements:thm:D3-entT-1}{%
\isa{\isactrlbold {\isasymnot}\isactrlbold A\ \isactrlbold {\isasymcdot}\ {\isacharparenleft}{\kern0pt}\isactrlbold {\isasymlambda}{\isacharparenleft}{\kern0pt}\isactrlbold {\isasymnot}\isafree{chk}\ \isactrlbold v\isactrlsub {\isadigit{0}}\ {\isacharparenleft}{\kern0pt}{\isasymupharpoonleft}{\isacharparenleft}{\kern0pt}\isactrlbold n{\isasymlbrace}\isavar{{\isasymphi}}{\isasymrbrace}{\isacharparenright}{\kern0pt}{\isacharparenright}{\kern0pt}{\isacharparenright}{\kern0pt}{\isacharparenright}{\kern0pt}\ {\isasymtriangleright}\ \isavar{{\isasymGamma}}\ {\isasymturnstile}\ \isactrlbold {\isasymnot}\isactrlbold A\ \isactrlbold {\isasymcdot}\ {\isacharparenleft}{\kern0pt}\isactrlbold {\isasymlambda}{\isacharparenleft}{\kern0pt}\isactrlbold {\isasymnot}\isafree{chk}\ \isactrlbold v\isactrlsub {\isadigit{0}}\ {\isacharparenleft}{\kern0pt}{\isasymupharpoonleft}{\isacharparenleft}{\kern0pt}\isactrlbold n{\isasymlbrace}\isactrlbold {\isasymnot}\isactrlbold A\ \isactrlbold {\isasymcdot}\ {\isacharparenleft}{\kern0pt}\isactrlbold {\isasymlambda}{\isacharparenleft}{\kern0pt}\isactrlbold {\isasymnot}\isafree{chk}\ \isactrlbold v\isactrlsub {\isadigit{0}}\ {\isacharparenleft}{\kern0pt}{\isasymupharpoonleft}{\isacharparenleft}{\kern0pt}\isactrlbold n{\isasymlbrace}\isavar{{\isasymphi}}{\isasymrbrace}{\isacharparenright}{\kern0pt}{\isacharparenright}{\kern0pt}{\isacharparenright}{\kern0pt}{\isacharparenright}{\kern0pt}{\isasymrbrace}{\isacharparenright}{\kern0pt}{\isacharparenright}{\kern0pt}{\isacharparenright}{\kern0pt}{\isacharparenright}{\kern0pt}}%
}%
\SNIP{SIGA-Paper-Statements:thm:D3G-entT-0}{%
\isakeywordONE{thm}\isamarkupfalse%
\ D{\isadigit{3}}G{\isacharunderscore}{\kern0pt}entT%
\isanewline%
}%
\SNIP{SIGA-Paper-Statements:thm:D3G-entT-1}{%
\isa{\isactrlbold {\isasymnot}\isactrlbold A\ \isactrlbold {\isasymcdot}\ {\isacharparenleft}{\kern0pt}\isactrlbold {\isasymlambda}{\isacharparenleft}{\kern0pt}\isactrlbold {\isasymnot}\isafree{chk}\ \isactrlbold v\isactrlsub {\isadigit{0}}\ {\isacharparenleft}{\kern0pt}{\isasymupharpoonleft}{\isacharparenleft}{\kern0pt}\isactrlbold n{\isasymlbrace}\isaconst{goedelGT}{\isasymrbrace}{\isacharparenright}{\kern0pt}{\isacharparenright}{\kern0pt}{\isacharparenright}{\kern0pt}{\isacharparenright}{\kern0pt}\ {\isasymtriangleright}\ \isavar{{\isasymGamma}}\ {\isasymturnstile}\ \isactrlbold {\isasymnot}\isactrlbold A\ \isactrlbold {\isasymcdot}\ {\isacharparenleft}{\kern0pt}\isactrlbold {\isasymlambda}{\isacharparenleft}{\kern0pt}\isactrlbold {\isasymnot}\isafree{chk}\ \isactrlbold v\isactrlsub {\isadigit{0}}\ {\isacharparenleft}{\kern0pt}{\isasymupharpoonleft}{\isacharparenleft}{\kern0pt}\isactrlbold n{\isasymlbrace}\isactrlbold {\isasymnot}\isaconst{goedelGT}{\isasymrbrace}{\isacharparenright}{\kern0pt}{\isacharparenright}{\kern0pt}{\isacharparenright}{\kern0pt}{\isacharparenright}{\kern0pt}}%
}%
\SNIP{SIGA-Paper-Statements:thm:expl-entT-0}{%
\isakeywordONE{thm}\isamarkupfalse%
\ expl{\isacharunderscore}{\kern0pt}entT%
\isanewline%
}%
\SNIP{SIGA-Paper-Statements:thm:expl-entT-1}{%
\isa{\isactrlbold {\isasymnot}\isactrlbold A\ \isactrlbold {\isasymcdot}\ {\isacharparenleft}{\kern0pt}\isactrlbold {\isasymlambda}{\isacharparenleft}{\kern0pt}\isactrlbold {\isasymnot}\isafree{chk}\ \isactrlbold v\isactrlsub {\isadigit{0}}\ {\isacharparenleft}{\kern0pt}{\isasymupharpoonleft}{\isacharparenleft}{\kern0pt}\isactrlbold n{\isasymlbrace}\isactrlbold {\isasymnot}\isavar{g}{\isasymrbrace}{\isacharparenright}{\kern0pt}{\isacharparenright}{\kern0pt}{\isacharparenright}{\kern0pt}{\isacharparenright}{\kern0pt}\ {\isasymtriangleright}\ \isactrlbold {\isasymnot}\isactrlbold A\ \isactrlbold {\isasymcdot}\ {\isacharparenleft}{\kern0pt}\isactrlbold {\isasymlambda}{\isacharparenleft}{\kern0pt}\isactrlbold {\isasymnot}\isafree{chk}\ \isactrlbold v\isactrlsub {\isadigit{0}}\ {\isacharparenleft}{\kern0pt}{\isasymupharpoonleft}{\isacharparenleft}{\kern0pt}\isactrlbold n{\isasymlbrace}\isavar{g}{\isasymrbrace}{\isacharparenright}{\kern0pt}{\isacharparenright}{\kern0pt}{\isacharparenright}{\kern0pt}{\isacharparenright}{\kern0pt}\ {\isasymtriangleright}\ \isavar{{\isasymGamma}}\ {\isasymturnstile}\ \isactrlbold {\isasymnot}\isactrlbold A\ \isactrlbold {\isasymcdot}\ {\isacharparenleft}{\kern0pt}\isactrlbold {\isasymlambda}{\isacharparenleft}{\kern0pt}\isactrlbold {\isasymnot}\isafree{chk}\ \isactrlbold v\isactrlsub {\isadigit{0}}\ {\isacharparenleft}{\kern0pt}{\isasymupharpoonleft}\isaconst{rga{\isachardot}{\kern0pt}cEq{\isadigit{0}}{\isadigit{1}}}{\isacharparenright}{\kern0pt}{\isacharparenright}{\kern0pt}{\isacharparenright}{\kern0pt}}%
}%
\SNIP{SIGA-Paper-Statements:context:g2-syn-0}{%
\isakeywordONE{context}\isamarkupfalse%
\ g{\isadigit{2}}{\isacharunderscore}{\kern0pt}syn%
}%
\SNIP{SIGA-Paper-Statements:thm:goedelST-eq-0}{%
\isakeywordONE{thm}\isamarkupfalse%
\ goedelST{\isacharunderscore}{\kern0pt}eq%
\isanewline%
}%
\SNIP{SIGA-Paper-Statements:thm:goedelST-eq-1}{%
\isa{{\isasymemptyset}\ {\isasymturnstile}\ \isaconst{goedelST}\ \isactrlbold {\isacharequal}{\kern0pt}\ \isactrlbold n{\isasymlbrace}\isaconst{goedelGT}{\isasymrbrace}}%
}%
\SNIP{SIGA-Paper-Statements:thm:goedelT-diag-ent-0}{%
\isakeywordONE{thm}\isamarkupfalse%
\ goedelT{\isacharunderscore}{\kern0pt}diag{\isacharunderscore}{\kern0pt}ent%
\isanewline%
}%
\SNIP{SIGA-Paper-Statements:thm:goedelT-diag-ent-1}{%
\isa{\isaconst{goedelGT}\ {\isasymtriangleright}\ {\isasymemptyset}\ {\isasymturnstile}\ \isactrlbold {\isasymnot}\isactrlbold {\isasymnot}\isactrlbold A\ \isactrlbold {\isasymcdot}\ {\isacharparenleft}{\kern0pt}\isactrlbold {\isasymlambda}{\isacharparenleft}{\kern0pt}\isactrlbold {\isasymnot}\isafree{chk}\ \isactrlbold v\isactrlsub {\isadigit{0}}\ {\isacharparenleft}{\kern0pt}{\isasymupharpoonleft}{\isacharparenleft}{\kern0pt}\isactrlbold n{\isasymlbrace}\isaconst{goedelGT}{\isasymrbrace}{\isacharparenright}{\kern0pt}{\isacharparenright}{\kern0pt}{\isacharparenright}{\kern0pt}{\isacharparenright}{\kern0pt}\ {\isasymand}\ \isactrlbold {\isasymnot}\isactrlbold {\isasymnot}\isactrlbold A\ \isactrlbold {\isasymcdot}\ {\isacharparenleft}{\kern0pt}\isactrlbold {\isasymlambda}{\isacharparenleft}{\kern0pt}\isactrlbold {\isasymnot}\isafree{chk}\ \isactrlbold v\isactrlsub {\isadigit{0}}\ {\isacharparenleft}{\kern0pt}{\isasymupharpoonleft}{\isacharparenleft}{\kern0pt}\isactrlbold n{\isasymlbrace}\isaconst{goedelGT}{\isasymrbrace}{\isacharparenright}{\kern0pt}{\isacharparenright}{\kern0pt}{\isacharparenright}{\kern0pt}{\isacharparenright}{\kern0pt}\ {\isasymtriangleright}\ {\isasymemptyset}\ {\isasymturnstile}\ \isaconst{goedelGT}}%
}%
\SNIP{SIGA-Paper-Statements:thm:goedelT-diag-neg-ent-0}{%
\isakeywordONE{thm}\isamarkupfalse%
\ goedelT{\isacharunderscore}{\kern0pt}diag{\isacharunderscore}{\kern0pt}neg{\isacharunderscore}{\kern0pt}ent%
\isanewline%
}%
\SNIP{SIGA-Paper-Statements:thm:goedelT-diag-neg-ent-1}{%
\isa{\isactrlbold {\isasymnot}\isaconst{goedelGT}\ {\isasymtriangleright}\ \isavar{{\isasymGamma}}\ {\isasymturnstile}\ \isactrlbold {\isasymnot}\isactrlbold A\ \isactrlbold {\isasymcdot}\ {\isacharparenleft}{\kern0pt}\isactrlbold {\isasymlambda}{\isacharparenleft}{\kern0pt}\isactrlbold {\isasymnot}\isafree{chk}\ \isactrlbold v\isactrlsub {\isadigit{0}}\ {\isacharparenleft}{\kern0pt}{\isasymupharpoonleft}{\isacharparenleft}{\kern0pt}\isactrlbold n{\isasymlbrace}\isaconst{goedelGT}{\isasymrbrace}{\isacharparenright}{\kern0pt}{\isacharparenright}{\kern0pt}{\isacharparenright}{\kern0pt}{\isacharparenright}{\kern0pt}\ {\isasymand}\ \isactrlbold {\isasymnot}\isactrlbold A\ \isactrlbold {\isasymcdot}\ {\isacharparenleft}{\kern0pt}\isactrlbold {\isasymlambda}{\isacharparenleft}{\kern0pt}\isactrlbold {\isasymnot}\isafree{chk}\ \isactrlbold v\isactrlsub {\isadigit{0}}\ {\isacharparenleft}{\kern0pt}{\isasymupharpoonleft}{\isacharparenleft}{\kern0pt}\isactrlbold n{\isasymlbrace}\isaconst{goedelGT}{\isasymrbrace}{\isacharparenright}{\kern0pt}{\isacharparenright}{\kern0pt}{\isacharparenright}{\kern0pt}{\isacharparenright}{\kern0pt}\ {\isasymtriangleright}\ \isavar{{\isasymGamma}}\ {\isasymturnstile}\ \isactrlbold {\isasymnot}\isaconst{goedelGT}}%
}%
\SNIP{SIGA-Paper-Statements:thm:iPrcT-dec-0}{%
\isakeywordONE{thm}\isamarkupfalse%
\ iPrcT{\isacharunderscore}{\kern0pt}dec%
\isanewline%
}%
\SNIP{SIGA-Paper-Statements:thm:iPrcT-dec-1}{%
\isa{\isavar{{\isasymGamma}}\ {\isasymturnstile}\ \isavar{c}\ \isactrlbold N\ {\isasymLongrightarrow}\ \isactrlbold v\isactrlsub {\isadigit{0}}\ \isactrlbold N\ {\isasymtriangleright}\ {\isasymupharpoonleft}\isavar{{\isasymGamma}}\ {\isasymturnstile}\ \isafree{chk}\ \isactrlbold v\isactrlsub {\isadigit{0}}\ {\isacharparenleft}{\kern0pt}{\isasymupharpoonleft}\isavar{c}{\isacharparenright}{\kern0pt}\ \isactrlbold B}%
}%
\SNIP{SIGA-Paper-Statements:thm:iPrcT-transfer-0}{%
\isakeywordONE{thm}\isamarkupfalse%
\ iPrcT{\isacharunderscore}{\kern0pt}transfer%
\isanewline%
}%
\SNIP{SIGA-Paper-Statements:thm:iPrcT-transfer-1}{%
\isa{{\isasymlbrakk}\isaconst{Syntax{\isacharunderscore}{\kern0pt}Term{\isachardot}{\kern0pt}closed}\ \isavar{a}{\isacharsemicolon}{\kern0pt}\ \isaconst{Syntax{\isacharunderscore}{\kern0pt}Term{\isachardot}{\kern0pt}closed}\ \isavar{b}{\isacharsemicolon}{\kern0pt}\ \isaconst{wft}\ \isavar{a}{\isacharsemicolon}{\kern0pt}\ {\isasymAnd}\isabound{{\isasymDelta}}\ \isabound{v}{\isachardot}{\kern0pt}\ {\isasymlbrakk}\isabound{{\isasymDelta}}\ {\isasymturnstile}\ \isabound{v}\ \isactrlbold N{\isacharsemicolon}{\kern0pt}\ \isabound{{\isasymDelta}}\ {\isasymturnstile}\ \isafree{chk}\ \isabound{v}\ \isavar{a}{\isasymrbrakk}\ {\isasymLongrightarrow}\ \isabound{{\isasymDelta}}\ {\isasymturnstile}\ \isavar{T}\ \isabound{v}\ \isactrlbold N\ {\isasymand}\ \isabound{{\isasymDelta}}\ {\isasymturnstile}\ \isafree{chk}\ {\isacharparenleft}{\kern0pt}\isavar{T}\ \isabound{v}{\isacharparenright}{\kern0pt}\ \isavar{b}{\isasymrbrakk}\ {\isasymLongrightarrow}\ \isactrlbold {\isasymnot}\isactrlbold A\ \isactrlbold {\isasymcdot}\ {\isacharparenleft}{\kern0pt}\isactrlbold {\isasymlambda}{\isacharparenleft}{\kern0pt}\isactrlbold {\isasymnot}\isafree{chk}\ \isactrlbold v\isactrlsub {\isadigit{0}}\ {\isacharparenleft}{\kern0pt}{\isasymupharpoonleft}\isavar{a}{\isacharparenright}{\kern0pt}{\isacharparenright}{\kern0pt}{\isacharparenright}{\kern0pt}\ {\isasymtriangleright}\ \isavar{{\isasymGamma}}\ {\isasymturnstile}\ \isactrlbold {\isasymnot}\isactrlbold A\ \isactrlbold {\isasymcdot}\ {\isacharparenleft}{\kern0pt}\isactrlbold {\isasymlambda}{\isacharparenleft}{\kern0pt}\isactrlbold {\isasymnot}\isafree{chk}\ \isactrlbold v\isactrlsub {\isadigit{0}}\ {\isacharparenleft}{\kern0pt}{\isasymupharpoonleft}\isavar{b}{\isacharparenright}{\kern0pt}{\isacharparenright}{\kern0pt}{\isacharparenright}{\kern0pt}}%
}%
\SNIP{SIGA-Paper-Statements:thm:iPrcT-transfer2-0}{%
\isakeywordONE{thm}\isamarkupfalse%
\ iPrcT{\isacharunderscore}{\kern0pt}transfer{\isadigit{2}}%
\isanewline%
}%
\SNIP{SIGA-Paper-Statements:thm:iPrcT-transfer2-1}{%
\isa{{\isasymlbrakk}\isaconst{Syntax{\isacharunderscore}{\kern0pt}Term{\isachardot}{\kern0pt}closed}\ \isavar{a}{\isacharsemicolon}{\kern0pt}\ \isaconst{Syntax{\isacharunderscore}{\kern0pt}Term{\isachardot}{\kern0pt}closed}\ \isavar{b}{\isacharsemicolon}{\kern0pt}\ \isaconst{Syntax{\isacharunderscore}{\kern0pt}Term{\isachardot}{\kern0pt}closed}\ \isavar{c}{\isacharsemicolon}{\kern0pt}\ \isaconst{wft}\ \isavar{a}{\isacharsemicolon}{\kern0pt}\ \isaconst{wft}\ \isavar{b}{\isacharsemicolon}{\kern0pt}\ {\isasymAnd}\isabound{{\isasymDelta}}\ \isabound{u}\ \isabound{v}{\isachardot}{\kern0pt}\ {\isasymlbrakk}\isabound{{\isasymDelta}}\ {\isasymturnstile}\ \isabound{u}\ \isactrlbold N{\isacharsemicolon}{\kern0pt}\ \isabound{{\isasymDelta}}\ {\isasymturnstile}\ \isabound{v}\ \isactrlbold N{\isacharsemicolon}{\kern0pt}\ \isabound{{\isasymDelta}}\ {\isasymturnstile}\ \isafree{chk}\ \isabound{u}\ \isavar{a}{\isacharsemicolon}{\kern0pt}\ \isabound{{\isasymDelta}}\ {\isasymturnstile}\ \isafree{chk}\ \isabound{v}\ \isavar{b}{\isasymrbrakk}\ {\isasymLongrightarrow}\ \isabound{{\isasymDelta}}\ {\isasymturnstile}\ \isavar{T}\ \isabound{u}\ \isabound{v}\ \isactrlbold N\ {\isasymand}\ \isabound{{\isasymDelta}}\ {\isasymturnstile}\ \isafree{chk}\ {\isacharparenleft}{\kern0pt}\isavar{T}\ \isabound{u}\ \isabound{v}{\isacharparenright}{\kern0pt}\ \isavar{c}{\isasymrbrakk}\ {\isasymLongrightarrow}\ \isactrlbold {\isasymnot}\isactrlbold A\ \isactrlbold {\isasymcdot}\ {\isacharparenleft}{\kern0pt}\isactrlbold {\isasymlambda}{\isacharparenleft}{\kern0pt}\isactrlbold {\isasymnot}\isafree{chk}\ \isactrlbold v\isactrlsub {\isadigit{0}}\ {\isacharparenleft}{\kern0pt}{\isasymupharpoonleft}\isavar{b}{\isacharparenright}{\kern0pt}{\isacharparenright}{\kern0pt}{\isacharparenright}{\kern0pt}\ {\isasymtriangleright}\ \isactrlbold {\isasymnot}\isactrlbold A\ \isactrlbold {\isasymcdot}\ {\isacharparenleft}{\kern0pt}\isactrlbold {\isasymlambda}{\isacharparenleft}{\kern0pt}\isactrlbold {\isasymnot}\isafree{chk}\ \isactrlbold v\isactrlsub {\isadigit{0}}\ {\isacharparenleft}{\kern0pt}{\isasymupharpoonleft}\isavar{a}{\isacharparenright}{\kern0pt}{\isacharparenright}{\kern0pt}{\isacharparenright}{\kern0pt}\ {\isasymtriangleright}\ \isavar{{\isasymGamma}}\ {\isasymturnstile}\ \isactrlbold {\isasymnot}\isactrlbold A\ \isactrlbold {\isasymcdot}\ {\isacharparenleft}{\kern0pt}\isactrlbold {\isasymlambda}{\isacharparenleft}{\kern0pt}\isactrlbold {\isasymnot}\isafree{chk}\ \isactrlbold v\isactrlsub {\isadigit{0}}\ {\isacharparenleft}{\kern0pt}{\isasymupharpoonleft}\isavar{c}{\isacharparenright}{\kern0pt}{\isacharparenright}{\kern0pt}{\isacharparenright}{\kern0pt}}%
}%
\SNIP{SIGA-Paper-Statements:thm:ConT-def-0}{%
\isakeywordONE{thm}\isamarkupfalse%
\ ConT{\isacharunderscore}{\kern0pt}def%
\isanewline%
}%
\SNIP{SIGA-Paper-Statements:thm:ConT-def-1}{%
\isa{\isaconst{ConT}\ {\isasymequiv}\ \isactrlbold A\ \isactrlbold {\isasymcdot}\ {\isacharparenleft}{\kern0pt}\isactrlbold {\isasymlambda}{\isacharparenleft}{\kern0pt}\isactrlbold {\isasymnot}\isafree{chk}\ \isactrlbold v\isactrlsub {\isadigit{0}}\ \isaconst{rga{\isachardot}{\kern0pt}cEq{\isadigit{0}}{\isadigit{1}}}{\isacharparenright}{\kern0pt}{\isacharparenright}{\kern0pt}}%
}%
\SNIP{SIGA-Paper-Statements:context:gcalc-sig-strip-0}{%
\isakeywordONE{context}\isamarkupfalse%
\ gcalc{\isacharunderscore}{\kern0pt}sig{\isacharunderscore}{\kern0pt}strip%
}%
\SNIP{SIGA-Paper-Statements:thm:sigma-contrapos-0}{%
\isakeywordONE{thm}\isamarkupfalse%
\ sigma{\isacharunderscore}{\kern0pt}contrapos%
\isanewline%
}%
\SNIP{SIGA-Paper-Statements:thm:sigma-contrapos-1}{%
\isa{{\isasymlbrakk}\isactrlbold v\isactrlsub {\isadigit{0}}\ \isactrlbold N\ {\isasymtriangleright}\ {\isasymupharpoonleft}\isavar{{\isasymGamma}}\ {\isasymturnstile}\ \isavar{D}\ \isactrlbold B{\isacharsemicolon}{\kern0pt}\ \isactrlbold {\isasymnot}\isactrlbold A\ \isactrlbold {\isasymcdot}\ {\isacharparenleft}{\kern0pt}\isactrlbold {\isasymlambda}{\isacharparenleft}{\kern0pt}\isactrlbold {\isasymnot}\isavar{D}{\isacharparenright}{\kern0pt}{\isacharparenright}{\kern0pt}\ {\isasymtriangleright}\ \isavar{{\isasymGamma}}\ {\isasymturnstile}\ \isavar{B}{\isasymrbrakk}\ {\isasymLongrightarrow}\ \isactrlbold {\isasymnot}\isavar{B}\ {\isasymtriangleright}\ \isavar{{\isasymGamma}}\ {\isasymturnstile}\ \isactrlbold {\isasymnot}\isactrlbold {\isasymnot}\isactrlbold A\ \isactrlbold {\isasymcdot}\ {\isacharparenleft}{\kern0pt}\isactrlbold {\isasymlambda}{\isacharparenleft}{\kern0pt}\isactrlbold {\isasymnot}\isavar{D}{\isacharparenright}{\kern0pt}{\isacharparenright}{\kern0pt}}%
}%
\SNIP{SIGA-Paper-Statements:thm:c3x-fkU-of-fk0-0}{%
\isakeywordONE{thm}\isamarkupfalse%
\ c{\isadigit{3}}x{\isacharunderscore}{\kern0pt}fkU{\isacharunderscore}{\kern0pt}of{\isacharunderscore}{\kern0pt}fk{\isadigit{0}}%
\isanewline%
}%
\SNIP{SIGA-Paper-Statements:thm:c3x-fkU-of-fk0-1}{%
\isa{\isaconst{c{\isadigit{3}}x{\isacharunderscore}{\kern0pt}fk{\isadigit{0}}}\ \isavar{slt}\ \isavar{sR}\ \isavar{E}\ \isavar{ar}\ \isavar{lv}\ \isavar{ante}\ \isavar{bnd}\ \isavar{Phi}\ \isavar{sps}\ \isavar{kT}\ \isavar{kH}\ \isavar{pT}\ \isavar{pH}\ \isavar{sT}\ \isavar{E{\isadigit{0}}{\isachardot}{\kern0pt}{\isadigit{0}}}\ \isavar{Mi}\ \isavar{Ar}\ \isavar{Tm}\ \isavar{ks}\ {\isasymLongrightarrow}\ \isaconst{c{\isadigit{3}}x{\isacharunderscore}{\kern0pt}fkU}\ \isavar{slt}\ \isavar{sR}\ \isavar{E}\ \isavar{ar}\ \isavar{lv}\ \isavar{ante}\ \isavar{bnd}\ \isavar{Phi}\ \isavar{sps}\ \isaconst{rga{\isachardot}{\kern0pt}fkiGzU}\ \isavar{Wd}\ \isavar{kT}\ \isavar{kH}\ \isavar{pT}\ \isavar{pH}\ \isavar{sT}\ \isavar{E{\isadigit{0}}{\isachardot}{\kern0pt}{\isadigit{0}}}\ \isavar{Mi}\ \isavar{Ar}\ \isavar{Tm}\ \isavar{ks}}%
}%
\SNIP{SIGA-Paper-Statements:context:rga+50-0}{%
\isakeywordONE{context}\isamarkupfalse%
\ rga%
}%
\SNIP{SIGA-Paper-Statements:thm:stw-fk0-0}{%
\isakeywordONE{thm}\isamarkupfalse%
\ stw{\isacharunderscore}{\kern0pt}fk{\isadigit{0}}%
\isanewline%
}%
\SNIP{SIGA-Paper-Statements:thm:stw-fk0-1}{%
\isa{\isaconst{c{\isadigit{3}}x{\isacharunderscore}{\kern0pt}fk{\isadigit{0}}}\ \isaconst{sri{\isacharunderscore}{\kern0pt}nlt}\ \isaconst{sri{\isacharunderscore}{\kern0pt}nR}\ {\isacharparenleft}{\kern0pt}\isaconst{stwE}\ {\isacharparenleft}{\kern0pt}\isaconst{Suc}\ \isavar{n}{\isacharparenright}{\kern0pt}{\isacharparenright}{\kern0pt}\ \isaconst{stwAr}\ \isaconst{stwLv}\ \isaconst{stwAnte}\ {\isacharparenleft}{\kern0pt}{\isasymlambda}{\isacharunderscore}{\kern0pt}\ {\isacharunderscore}{\kern0pt}{\isachardot}{\kern0pt}\ {\isacharbrackleft}{\kern0pt}{\isacharbrackright}{\kern0pt}{\isacharparenright}{\kern0pt}\ {\isacharparenleft}{\kern0pt}\isaconst{c{\isadigit{3}}xPhi}\ {\isacharparenleft}{\kern0pt}\isaconst{stwS}\ {\isacharparenleft}{\kern0pt}\isaconst{Suc}\ \isavar{n}{\isacharparenright}{\kern0pt}{\isacharparenright}{\kern0pt}{\isacharparenright}{\kern0pt}\ {\isacharparenleft}{\kern0pt}\isaconst{stwS}\ {\isacharparenleft}{\kern0pt}\isaconst{Suc}\ \isavar{n}{\isacharparenright}{\kern0pt}{\isacharparenright}{\kern0pt}\ {\isacharparenleft}{\kern0pt}{\isadigit{1}}{\isadigit{2}}\ {\isacharplus}{\kern0pt}\ {\isadigit{2}}\ {\isacharasterisk}{\kern0pt}\ \isavar{n}{\isacharparenright}{\kern0pt}\ {\isacharparenleft}{\kern0pt}{\isadigit{1}}{\isadigit{3}}\ {\isacharplus}{\kern0pt}\ {\isadigit{2}}\ {\isacharasterisk}{\kern0pt}\ \isavar{n}{\isacharparenright}{\kern0pt}\ {\isacharbrackleft}{\kern0pt}{\isacharbrackright}{\kern0pt}\ {\isacharbrackleft}{\kern0pt}{\isacharbrackright}{\kern0pt}\ \isaconst{trmNat}\ {\isacharparenleft}{\kern0pt}\isaconst{stwE}\ \isavar{n}{\isacharparenright}{\kern0pt}\ {\isacharparenleft}{\kern0pt}\isaconst{finMemIdx}\ {\isacharbrackleft}{\kern0pt}{\isadigit{1}}{\isadigit{0}}{\isachardot}{\kern0pt}{\isachardot}{\kern0pt}{\isacharless}{\kern0pt}{\isadigit{1}}{\isadigit{2}}\ {\isacharplus}{\kern0pt}\ {\isadigit{2}}\ {\isacharasterisk}{\kern0pt}\ \isavar{n}{\isacharbrackright}{\kern0pt}{\isacharparenright}{\kern0pt}\ {\isacharparenleft}{\kern0pt}\isaconst{finTabIdx}\ {\isacharbrackleft}{\kern0pt}{\isadigit{1}}{\isadigit{0}}{\isachardot}{\kern0pt}{\isachardot}{\kern0pt}{\isacharless}{\kern0pt}{\isadigit{1}}{\isadigit{2}}\ {\isacharplus}{\kern0pt}\ {\isadigit{2}}\ {\isacharasterisk}{\kern0pt}\ \isavar{n}{\isacharbrackright}{\kern0pt}\ \isaconst{stwAr}{\isacharparenright}{\kern0pt}\ {\isacharparenleft}{\kern0pt}\isaconst{finTabIdx}\ {\isacharbrackleft}{\kern0pt}{\isadigit{1}}{\isadigit{0}}{\isachardot}{\kern0pt}{\isachardot}{\kern0pt}{\isacharless}{\kern0pt}{\isadigit{1}}{\isadigit{2}}\ {\isacharplus}{\kern0pt}\ {\isadigit{2}}\ {\isacharasterisk}{\kern0pt}\ \isavar{n}{\isacharbrackright}{\kern0pt}\ {\isacharparenleft}{\kern0pt}{\isasymlambda}\isabound{k}{\isachardot}{\kern0pt}\ {\isasymlbrace}\isaconst{stwAnte}\ \isabound{k}\ {\isacharparenleft}{\kern0pt}\isaconst{map}\ \isaconst{trmVar}\ {\isacharbrackleft}{\kern0pt}{\isadigit{0}}{\isachardot}{\kern0pt}{\isachardot}{\kern0pt}{\isacharless}{\kern0pt}\isaconst{stwAr}\ \isabound{k}{\isacharbrackright}{\kern0pt}{\isacharparenright}{\kern0pt}{\isasymrbrace}{\isacharparenright}{\kern0pt}{\isacharparenright}{\kern0pt}\ {\isacharbrackleft}{\kern0pt}{\isadigit{1}}{\isadigit{0}}{\isachardot}{\kern0pt}{\isachardot}{\kern0pt}{\isacharless}{\kern0pt}{\isadigit{1}}{\isadigit{2}}\ {\isacharplus}{\kern0pt}\ {\isadigit{2}}\ {\isacharasterisk}{\kern0pt}\ \isavar{n}{\isacharbrackright}{\kern0pt}}%
}%
\SNIP{SIGA-Paper-Statements:thm:stw-fkU-0}{%
\isakeywordONE{thm}\isamarkupfalse%
\ stw{\isacharunderscore}{\kern0pt}fkU%
\isanewline%
}%
\SNIP{SIGA-Paper-Statements:thm:stw-fkU-1}{%
\isa{\isaconst{c{\isadigit{3}}x{\isacharunderscore}{\kern0pt}fkU}\ \isaconst{sri{\isacharunderscore}{\kern0pt}nlt}\ \isaconst{sri{\isacharunderscore}{\kern0pt}nR}\ {\isacharparenleft}{\kern0pt}\isaconst{stwE}\ {\isacharparenleft}{\kern0pt}\isaconst{Suc}\ \isavar{n}{\isacharparenright}{\kern0pt}{\isacharparenright}{\kern0pt}\ \isaconst{stwAr}\ \isaconst{stwLv}\ \isaconst{stwAnte}\ {\isacharparenleft}{\kern0pt}{\isasymlambda}{\isacharunderscore}{\kern0pt}\ {\isacharunderscore}{\kern0pt}{\isachardot}{\kern0pt}\ {\isacharbrackleft}{\kern0pt}{\isacharbrackright}{\kern0pt}{\isacharparenright}{\kern0pt}\ {\isacharparenleft}{\kern0pt}\isaconst{c{\isadigit{3}}xPhi}\ {\isacharparenleft}{\kern0pt}\isaconst{stwS}\ {\isacharparenleft}{\kern0pt}\isaconst{Suc}\ \isavar{n}{\isacharparenright}{\kern0pt}{\isacharparenright}{\kern0pt}{\isacharparenright}{\kern0pt}\ {\isacharparenleft}{\kern0pt}\isaconst{stwS}\ {\isacharparenleft}{\kern0pt}\isaconst{Suc}\ \isavar{n}{\isacharparenright}{\kern0pt}{\isacharparenright}{\kern0pt}\ \isaconst{fkiGzU}\ \isavar{Wd}\ {\isacharparenleft}{\kern0pt}{\isadigit{1}}{\isadigit{2}}\ {\isacharplus}{\kern0pt}\ {\isadigit{2}}\ {\isacharasterisk}{\kern0pt}\ \isavar{n}{\isacharparenright}{\kern0pt}\ {\isacharparenleft}{\kern0pt}{\isadigit{1}}{\isadigit{3}}\ {\isacharplus}{\kern0pt}\ {\isadigit{2}}\ {\isacharasterisk}{\kern0pt}\ \isavar{n}{\isacharparenright}{\kern0pt}\ {\isacharbrackleft}{\kern0pt}{\isacharbrackright}{\kern0pt}\ {\isacharbrackleft}{\kern0pt}{\isacharbrackright}{\kern0pt}\ \isaconst{trmNat}\ {\isacharparenleft}{\kern0pt}\isaconst{stwE}\ \isavar{n}{\isacharparenright}{\kern0pt}\ {\isacharparenleft}{\kern0pt}\isaconst{finMemIdx}\ {\isacharbrackleft}{\kern0pt}{\isadigit{1}}{\isadigit{0}}{\isachardot}{\kern0pt}{\isachardot}{\kern0pt}{\isacharless}{\kern0pt}{\isadigit{1}}{\isadigit{2}}\ {\isacharplus}{\kern0pt}\ {\isadigit{2}}\ {\isacharasterisk}{\kern0pt}\ \isavar{n}{\isacharbrackright}{\kern0pt}{\isacharparenright}{\kern0pt}\ {\isacharparenleft}{\kern0pt}\isaconst{finTabIdx}\ {\isacharbrackleft}{\kern0pt}{\isadigit{1}}{\isadigit{0}}{\isachardot}{\kern0pt}{\isachardot}{\kern0pt}{\isacharless}{\kern0pt}{\isadigit{1}}{\isadigit{2}}\ {\isacharplus}{\kern0pt}\ {\isadigit{2}}\ {\isacharasterisk}{\kern0pt}\ \isavar{n}{\isacharbrackright}{\kern0pt}\ \isaconst{stwAr}{\isacharparenright}{\kern0pt}\ {\isacharparenleft}{\kern0pt}\isaconst{finTabIdx}\ {\isacharbrackleft}{\kern0pt}{\isadigit{1}}{\isadigit{0}}{\isachardot}{\kern0pt}{\isachardot}{\kern0pt}{\isacharless}{\kern0pt}{\isadigit{1}}{\isadigit{2}}\ {\isacharplus}{\kern0pt}\ {\isadigit{2}}\ {\isacharasterisk}{\kern0pt}\ \isavar{n}{\isacharbrackright}{\kern0pt}\ {\isacharparenleft}{\kern0pt}{\isasymlambda}\isabound{k}{\isachardot}{\kern0pt}\ {\isasymlbrace}\isaconst{stwAnte}\ \isabound{k}\ {\isacharparenleft}{\kern0pt}\isaconst{map}\ \isaconst{trmVar}\ {\isacharbrackleft}{\kern0pt}{\isadigit{0}}{\isachardot}{\kern0pt}{\isachardot}{\kern0pt}{\isacharless}{\kern0pt}\isaconst{stwAr}\ \isabound{k}{\isacharbrackright}{\kern0pt}{\isacharparenright}{\kern0pt}{\isasymrbrace}{\isacharparenright}{\kern0pt}{\isacharparenright}{\kern0pt}\ {\isacharbrackleft}{\kern0pt}{\isadigit{1}}{\isadigit{0}}{\isachardot}{\kern0pt}{\isachardot}{\kern0pt}{\isacharless}{\kern0pt}{\isadigit{1}}{\isadigit{2}}\ {\isacharplus}{\kern0pt}\ {\isadigit{2}}\ {\isacharasterisk}{\kern0pt}\ \isavar{n}{\isacharbrackright}{\kern0pt}}%
}%
\SNIP{SIGA-Paper-Statements:thm:stw-host-0}{%
\isakeywordONE{thm}\isamarkupfalse%
\ stw{\isacharunderscore}{\kern0pt}host%
\isanewline%
}%
\SNIP{SIGA-Paper-Statements:thm:stw-host-1}{%
\isa{\isaconst{sgf{\isacharunderscore}{\kern0pt}host}\ \isaconst{sri{\isacharunderscore}{\kern0pt}nlt}\ \isaconst{sri{\isacharunderscore}{\kern0pt}nR}\ {\isacharparenleft}{\kern0pt}\isaconst{stwE}\ \isavar{n}{\isacharparenright}{\kern0pt}\ \isaconst{stwAr}\ \isaconst{stwLv}\ \isaconst{stwAnte}}%
}%
\SNIP{SIGA-Paper-Statements:thm:stw-trcC-top-0}{%
\isakeywordONE{thm}\isamarkupfalse%
\ stw{\isacharunderscore}{\kern0pt}trcC{\isacharunderscore}{\kern0pt}top%
\isanewline%
}%
\SNIP{SIGA-Paper-Statements:thm:stw-trcC-top-1}{%
\isa{\isaconst{c{\isadigit{3}}x{\isacharunderscore}{\kern0pt}trcC}\ \isaconst{sri{\isacharunderscore}{\kern0pt}nlt}\ \isaconst{sri{\isacharunderscore}{\kern0pt}nR}\ {\isacharparenleft}{\kern0pt}\isaconst{stwE}\ {\isacharparenleft}{\kern0pt}\isaconst{Suc}\ \isavar{n}{\isacharparenright}{\kern0pt}{\isacharparenright}{\kern0pt}\ \isaconst{stwAr}\ \isaconst{stwLv}\ \isaconst{stwAnte}\ {\isacharparenleft}{\kern0pt}\isaconst{c{\isadigit{3}}xPhi}\ {\isacharparenleft}{\kern0pt}\isaconst{stwS}\ {\isacharparenleft}{\kern0pt}\isaconst{Suc}\ \isavar{n}{\isacharparenright}{\kern0pt}{\isacharparenright}{\kern0pt}{\isacharparenright}{\kern0pt}\ {\isacharparenleft}{\kern0pt}\isaconst{stwS}\ {\isacharparenleft}{\kern0pt}\isaconst{Suc}\ \isavar{n}{\isacharparenright}{\kern0pt}{\isacharparenright}{\kern0pt}}%
}%
\SNIP{SIGA-Paper-Statements:thm:stw-trcCG-top-0}{%
\isakeywordONE{thm}\isamarkupfalse%
\ stw{\isacharunderscore}{\kern0pt}trcCG{\isacharunderscore}{\kern0pt}top%
\isanewline%
}%
\SNIP{SIGA-Paper-Statements:thm:stw-trcCG-top-1}{%
\isa{\isaconst{c{\isadigit{3}}x{\isacharunderscore}{\kern0pt}trcCG}\ \isaconst{sri{\isacharunderscore}{\kern0pt}nlt}\ \isaconst{sri{\isacharunderscore}{\kern0pt}nR}\ {\isacharparenleft}{\kern0pt}\isaconst{stwE}\ {\isacharparenleft}{\kern0pt}\isaconst{Suc}\ \isavar{n}{\isacharparenright}{\kern0pt}{\isacharparenright}{\kern0pt}\ \isaconst{stwAr}\ \isaconst{stwLv}\ \isaconst{stwAnte}\ {\isacharparenleft}{\kern0pt}{\isasymlambda}{\isacharunderscore}{\kern0pt}\ {\isacharunderscore}{\kern0pt}{\isachardot}{\kern0pt}\ {\isacharbrackleft}{\kern0pt}{\isacharbrackright}{\kern0pt}{\isacharparenright}{\kern0pt}\ {\isacharparenleft}{\kern0pt}\isaconst{c{\isadigit{3}}xPhi}\ {\isacharparenleft}{\kern0pt}\isaconst{stwS}\ {\isacharparenleft}{\kern0pt}\isaconst{Suc}\ \isavar{n}{\isacharparenright}{\kern0pt}{\isacharparenright}{\kern0pt}{\isacharparenright}{\kern0pt}\ {\isacharparenleft}{\kern0pt}\isaconst{stwS}\ {\isacharparenleft}{\kern0pt}\isaconst{Suc}\ \isavar{n}{\isacharparenright}{\kern0pt}{\isacharparenright}{\kern0pt}}%
}%
\SNIP{SIGA-Paper-Statements:thm:stw-tab-lv-0}{%
\isakeywordONE{thm}\isamarkupfalse%
\ stw{\isacharunderscore}{\kern0pt}tab{\isacharunderscore}{\kern0pt}lv%
\isanewline%
}%
\SNIP{SIGA-Paper-Statements:thm:stw-tab-lv-1}{%
\isa{\isaconst{sri{\isacharunderscore}{\kern0pt}tab{\isacharunderscore}{\kern0pt}lv}\ \isaconst{sri{\isacharunderscore}{\kern0pt}nlt}\ \isaconst{sri{\isacharunderscore}{\kern0pt}nR}\ {\isacharparenleft}{\kern0pt}\isaconst{stwE}\ \isavar{n}{\isacharparenright}{\kern0pt}\ \isaconst{stwAr}\ \isaconst{stwLv}\ \isaconst{stwAnte}}%
}%
\SNIP{SIGA-Paper-Statements:thm:stw-tab-re-0}{%
\isakeywordONE{thm}\isamarkupfalse%
\ stw{\isacharunderscore}{\kern0pt}tab{\isacharunderscore}{\kern0pt}re%
\isanewline%
}%
\SNIP{SIGA-Paper-Statements:thm:stw-tab-re-1}{%
\isa{\isaconst{sri{\isacharunderscore}{\kern0pt}tab{\isacharunderscore}{\kern0pt}re}\ \isaconst{sri{\isacharunderscore}{\kern0pt}nlt}\ \isaconst{sri{\isacharunderscore}{\kern0pt}nR}\ {\isacharparenleft}{\kern0pt}\isaconst{stwE}\ \isavar{n}{\isacharparenright}{\kern0pt}\ \isaconst{stwAr}\ \isaconst{stwLv}\ \isaconst{stwAnte}\ {\isacharparenleft}{\kern0pt}\isaconst{sri{\isacharunderscore}{\kern0pt}arF}\ {\isacharparenleft}{\kern0pt}\isaconst{stwE}\ \isavar{n}{\isacharparenright}{\kern0pt}\ \isaconst{stwAr}{\isacharparenright}{\kern0pt}\ {\isacharparenleft}{\kern0pt}\isaconst{sri{\isacharunderscore}{\kern0pt}anteF}\ {\isacharparenleft}{\kern0pt}\isaconst{stwE}\ \isavar{n}{\isacharparenright}{\kern0pt}\ \isaconst{stwAr}\ \isaconst{stwAnte}{\isacharparenright}{\kern0pt}}%
}%
\SNIP{SIGA-Paper-Statements:thm:stw-ConL-faithful-0}{%
\isakeywordONE{thm}\isamarkupfalse%
\ stw{\isacharunderscore}{\kern0pt}ConL{\isacharunderscore}{\kern0pt}faithful%
\isanewline%
}%
\SNIP{SIGA-Paper-Statements:thm:stw-ConL-faithful-1}{%
\isa{{\isasymforall}\isabound{Chk}{\isachardot}{\kern0pt}\ \isabound{Chk}\ {\isacharequal}{\kern0pt}\ \isaconst{drvChkIdxG}\ {\isacharparenleft}{\kern0pt}\isaconst{hostL}\ {\isacharparenleft}{\kern0pt}\isaconst{finMemIdx}\ {\isacharbrackleft}{\kern0pt}{\isadigit{1}}{\isadigit{0}}{\isachardot}{\kern0pt}{\isachardot}{\kern0pt}{\isacharless}{\kern0pt}{\isadigit{1}}{\isadigit{2}}\ {\isacharplus}{\kern0pt}\ {\isadigit{2}}\ {\isacharasterisk}{\kern0pt}\ \isavar{n}{\isacharbrackright}{\kern0pt}{\isacharparenright}{\kern0pt}\ {\isacharparenleft}{\kern0pt}\isaconst{finTabIdx}\ {\isacharbrackleft}{\kern0pt}{\isadigit{1}}{\isadigit{0}}{\isachardot}{\kern0pt}{\isachardot}{\kern0pt}{\isacharless}{\kern0pt}{\isadigit{1}}{\isadigit{2}}\ {\isacharplus}{\kern0pt}\ {\isadigit{2}}\ {\isacharasterisk}{\kern0pt}\ \isavar{n}{\isacharbrackright}{\kern0pt}\ \isaconst{stwAr}{\isacharparenright}{\kern0pt}\ {\isacharparenleft}{\kern0pt}\isaconst{finTabIdx}\ {\isacharbrackleft}{\kern0pt}{\isadigit{1}}{\isadigit{0}}{\isachardot}{\kern0pt}{\isachardot}{\kern0pt}{\isacharless}{\kern0pt}{\isadigit{1}}{\isadigit{2}}\ {\isacharplus}{\kern0pt}\ {\isadigit{2}}\ {\isacharasterisk}{\kern0pt}\ \isavar{n}{\isacharbrackright}{\kern0pt}\ {\isacharparenleft}{\kern0pt}{\isasymlambda}\isabound{k}{\isachardot}{\kern0pt}\ {\isasymlbrace}\isaconst{stwAnte}\ \isabound{k}\ {\isacharparenleft}{\kern0pt}\isaconst{map}\ \isaconst{trmVar}\ {\isacharbrackleft}{\kern0pt}{\isadigit{0}}{\isachardot}{\kern0pt}{\isachardot}{\kern0pt}{\isacharless}{\kern0pt}\isaconst{stwAr}\ \isabound{k}{\isacharbrackright}{\kern0pt}{\isacharparenright}{\kern0pt}{\isasymrbrace}{\isacharparenright}{\kern0pt}{\isacharparenright}{\kern0pt}\ {\isacharparenleft}{\kern0pt}\isaconst{hostLx}\ {\isacharparenleft}{\kern0pt}\isaconst{finMemIdx}\ {\isacharbrackleft}{\kern0pt}{\isadigit{1}}{\isadigit{0}}{\isachardot}{\kern0pt}{\isachardot}{\kern0pt}{\isacharless}{\kern0pt}{\isadigit{1}}{\isadigit{2}}\ {\isacharplus}{\kern0pt}\ {\isadigit{2}}\ {\isacharasterisk}{\kern0pt}\ \isavar{n}{\isacharbrackright}{\kern0pt}{\isacharparenright}{\kern0pt}\ {\isacharparenleft}{\kern0pt}\isaconst{chkGfixXIdx}\ {\isacharparenleft}{\kern0pt}\isaconst{miG}\ {\isacharparenleft}{\kern0pt}\isaconst{finMemIdx}\ {\isacharbrackleft}{\kern0pt}{\isadigit{1}}{\isadigit{0}}{\isachardot}{\kern0pt}{\isachardot}{\kern0pt}{\isacharless}{\kern0pt}{\isadigit{1}}{\isadigit{2}}\ {\isacharplus}{\kern0pt}\ {\isadigit{2}}\ {\isacharasterisk}{\kern0pt}\ \isavar{n}{\isacharbrackright}{\kern0pt}{\isacharparenright}{\kern0pt}{\isacharparenright}{\kern0pt}\ {\isacharparenleft}{\kern0pt}\isaconst{finTabIdx}\ {\isacharbrackleft}{\kern0pt}{\isadigit{1}}{\isadigit{0}}{\isachardot}{\kern0pt}{\isachardot}{\kern0pt}{\isacharless}{\kern0pt}{\isadigit{1}}{\isadigit{2}}\ {\isacharplus}{\kern0pt}\ {\isadigit{2}}\ {\isacharasterisk}{\kern0pt}\ \isavar{n}{\isacharbrackright}{\kern0pt}\ \isaconst{stwAr}{\isacharparenright}{\kern0pt}\ {\isacharparenleft}{\kern0pt}\isaconst{wftXdIdx}\ {\isacharparenleft}{\kern0pt}\isaconst{miG}\ {\isacharparenleft}{\kern0pt}\isaconst{finMemIdx}\ {\isacharbrackleft}{\kern0pt}{\isadigit{1}}{\isadigit{0}}{\isachardot}{\kern0pt}{\isachardot}{\kern0pt}{\isacharless}{\kern0pt}{\isadigit{1}}{\isadigit{2}}\ {\isacharplus}{\kern0pt}\ {\isadigit{2}}\ {\isacharasterisk}{\kern0pt}\ \isavar{n}{\isacharbrackright}{\kern0pt}{\isacharparenright}{\kern0pt}{\isacharparenright}{\kern0pt}{\isacharparenright}{\kern0pt}{\isacharparenright}{\kern0pt}{\isacharparenright}{\kern0pt}{\isacharparenright}{\kern0pt}\ {\isasymlongrightarrow}\ \isaconst{prf{\isacharunderscore}{\kern0pt}derives{\isachardot}{\kern0pt}entails}\ {\isacharparenleft}{\kern0pt}\isaconst{sri{\isacharunderscore}{\kern0pt}host{\isachardot}{\kern0pt}sri{\isacharunderscore}{\kern0pt}derives}\ {\isacharparenleft}{\kern0pt}\isaconst{stwE}\ {\isacharparenleft}{\kern0pt}\isaconst{Suc}\ \isavar{n}{\isacharparenright}{\kern0pt}{\isacharparenright}{\kern0pt}\ \isaconst{stwAr}\ \isaconst{stwAnte}\ {\isacharparenleft}{\kern0pt}\isaconst{sri{\isacharunderscore}{\kern0pt}tab{\isachardot}{\kern0pt}sgf{\isacharunderscore}{\kern0pt}gfix}\ {\isacharparenleft}{\kern0pt}\isaconst{stwE}\ {\isacharparenleft}{\kern0pt}\isaconst{Suc}\ \isavar{n}{\isacharparenright}{\kern0pt}{\isacharparenright}{\kern0pt}\ \isaconst{stwAr}{\isacharparenright}{\kern0pt}\ {\isacharparenleft}{\kern0pt}{\isasymlambda}{\isacharunderscore}{\kern0pt}\ {\isacharunderscore}{\kern0pt}{\isachardot}{\kern0pt}\ {\isacharbrackleft}{\kern0pt}{\isacharbrackright}{\kern0pt}{\isacharparenright}{\kern0pt}{\isacharparenright}{\kern0pt}\ {\isasymemptyset}\ {\isacharparenleft}{\kern0pt}\isactrlbold A\ \isactrlbold {\isasymcdot}\ {\isacharparenleft}{\kern0pt}\isactrlbold {\isasymlambda}{\isacharparenleft}{\kern0pt}\isactrlbold {\isasymnot}\isaconst{iChkD}\ \isabound{Chk}\ \isactrlbold v\isactrlsub {\isadigit{0}}\ \isaconst{cEq{\isadigit{0}}{\isadigit{1}}}{\isacharparenright}{\kern0pt}{\isacharparenright}{\kern0pt}{\isacharparenright}{\kern0pt}\ {\isasymand}\ {\isacharparenleft}{\kern0pt}{\isasymforall}\isabound{P}\ \isabound{c}{\isachardot}{\kern0pt}\ {\isacharparenleft}{\kern0pt}{\isasymemptyset}\ {\isasymturnstile}\ \isaconst{iChkD}\ \isabound{Chk}\ {\isacharparenleft}{\kern0pt}\isactrlbold n{\isasymlbrace}\isabound{P}{\isasymrbrace}{\isacharparenright}{\kern0pt}\ {\isacharparenleft}{\kern0pt}\isactrlbold n{\isasymlbrace}\isabound{c}{\isasymrbrace}{\isacharparenright}{\kern0pt}{\isacharparenright}{\kern0pt}\ {\isacharequal}{\kern0pt}\ \isaconst{prf{\isacharunderscore}{\kern0pt}derives{\isachardot}{\kern0pt}proves}\ {\isacharparenleft}{\kern0pt}\isaconst{sri{\isacharunderscore}{\kern0pt}host{\isachardot}{\kern0pt}sri{\isacharunderscore}{\kern0pt}derives}\ {\isacharparenleft}{\kern0pt}\isaconst{stwE}\ \isavar{n}{\isacharparenright}{\kern0pt}\ \isaconst{stwAr}\ \isaconst{stwAnte}\ {\isacharparenleft}{\kern0pt}\isaconst{sri{\isacharunderscore}{\kern0pt}tab{\isachardot}{\kern0pt}sgf{\isacharunderscore}{\kern0pt}gfix}\ {\isacharparenleft}{\kern0pt}\isaconst{stwE}\ \isavar{n}{\isacharparenright}{\kern0pt}\ \isaconst{stwAr}{\isacharparenright}{\kern0pt}\ {\isacharparenleft}{\kern0pt}{\isasymlambda}{\isacharunderscore}{\kern0pt}\ {\isacharunderscore}{\kern0pt}{\isachardot}{\kern0pt}\ {\isacharbrackleft}{\kern0pt}{\isacharbrackright}{\kern0pt}{\isacharparenright}{\kern0pt}{\isacharparenright}{\kern0pt}\ \isabound{P}\ {\isasymemptyset}\ \isabound{c}{\isacharparenright}{\kern0pt}}%
}%
\SNIP{SIGA-Paper-Statements:thm:stw-consistent-via-ConL-0}{%
\isakeywordONE{thm}\isamarkupfalse%
\ stw{\isacharunderscore}{\kern0pt}consistent{\isacharunderscore}{\kern0pt}via{\isacharunderscore}{\kern0pt}ConL%
\isanewline%
}%
\SNIP{SIGA-Paper-Statements:thm:stw-consistent-via-ConL-1}{%
\isa{{\isasymnot}\ \isaconst{prf{\isacharunderscore}{\kern0pt}derives{\isachardot}{\kern0pt}entails}\ {\isacharparenleft}{\kern0pt}\isaconst{sri{\isacharunderscore}{\kern0pt}host{\isachardot}{\kern0pt}sri{\isacharunderscore}{\kern0pt}derives}\ {\isacharparenleft}{\kern0pt}\isaconst{stwE}\ \isavar{n}{\isacharparenright}{\kern0pt}\ \isaconst{stwAr}\ \isaconst{stwAnte}\ {\isacharparenleft}{\kern0pt}\isaconst{sri{\isacharunderscore}{\kern0pt}tab{\isachardot}{\kern0pt}sgf{\isacharunderscore}{\kern0pt}gfix}\ {\isacharparenleft}{\kern0pt}\isaconst{stwE}\ \isavar{n}{\isacharparenright}{\kern0pt}\ \isaconst{stwAr}{\isacharparenright}{\kern0pt}\ {\isacharparenleft}{\kern0pt}{\isasymlambda}{\isacharunderscore}{\kern0pt}\ {\isacharunderscore}{\kern0pt}{\isachardot}{\kern0pt}\ {\isacharbrackleft}{\kern0pt}{\isacharbrackright}{\kern0pt}{\isacharparenright}{\kern0pt}{\isacharparenright}{\kern0pt}\ {\isasymemptyset}\ {\isacharparenleft}{\kern0pt}\isactrlbold {\isadigit{0}}\ \isactrlbold {\isacharequal}{\kern0pt}\ \isactrlbold n\isaconst{Suc}\ {\isadigit{0}}{\isacharparenright}{\kern0pt}}%
}%
\SNIP{SIGA-Paper-Statements:thm:stw-host-0-eq-0}{%
\isakeywordONE{thm}\isamarkupfalse%
\ stw{\isacharunderscore}{\kern0pt}host{\isacharunderscore}{\kern0pt}{\isadigit{0}}{\isacharunderscore}{\kern0pt}eq%
\isanewline%
}%
\SNIP{SIGA-Paper-Statements:thm:stw-host-0-eq-1}{%
\isa{\isaconst{sri{\isacharunderscore}{\kern0pt}host{\isachardot}{\kern0pt}sri{\isacharunderscore}{\kern0pt}derives}\ {\isacharparenleft}{\kern0pt}\isaconst{stwE}\ {\isadigit{0}}{\isacharparenright}{\kern0pt}\ \isaconst{stwAr}\ \isaconst{stwAnte}\ {\isacharparenleft}{\kern0pt}\isaconst{sri{\isacharunderscore}{\kern0pt}tab{\isachardot}{\kern0pt}sgf{\isacharunderscore}{\kern0pt}gfix}\ {\isacharparenleft}{\kern0pt}\isaconst{stwE}\ {\isadigit{0}}{\isacharparenright}{\kern0pt}\ \isaconst{stwAr}{\isacharparenright}{\kern0pt}\ {\isacharparenleft}{\kern0pt}{\isasymlambda}{\isacharunderscore}{\kern0pt}\ {\isacharunderscore}{\kern0pt}{\isachardot}{\kern0pt}\ {\isacharbrackleft}{\kern0pt}{\isacharbrackright}{\kern0pt}{\isacharparenright}{\kern0pt}\ {\isacharequal}{\kern0pt}\ \isaconst{sri{\isacharunderscore}{\kern0pt}host{\isachardot}{\kern0pt}sri{\isacharunderscore}{\kern0pt}derives}\ {\isacharbraceleft}{\kern0pt}{\isadigit{1}}{\isadigit{0}}{\isacharcomma}{\kern0pt}\ {\isadigit{1}}{\isadigit{1}}{\isacharbraceright}{\kern0pt}\ \isaconst{c{\isadigit{3}}{\isacharunderscore}{\kern0pt}ar}\ \isaconst{c{\isadigit{3}}{\isacharunderscore}{\kern0pt}ante}\ {\isacharparenleft}{\kern0pt}\isaconst{sri{\isacharunderscore}{\kern0pt}tab{\isachardot}{\kern0pt}sgf{\isacharunderscore}{\kern0pt}gfix}\ {\isacharbraceleft}{\kern0pt}{\isadigit{1}}{\isadigit{0}}{\isacharcomma}{\kern0pt}\ {\isadigit{1}}{\isadigit{1}}{\isacharbraceright}{\kern0pt}\ \isaconst{c{\isadigit{3}}{\isacharunderscore}{\kern0pt}ar}{\isacharparenright}{\kern0pt}\ {\isacharparenleft}{\kern0pt}{\isasymlambda}{\isacharunderscore}{\kern0pt}\ {\isacharunderscore}{\kern0pt}{\isachardot}{\kern0pt}\ {\isacharbrackleft}{\kern0pt}{\isacharbrackright}{\kern0pt}{\isacharparenright}{\kern0pt}}%
}%
\SNIP{SIGA-Paper-Statements:thm:stw-incl-tab-0}{%
\isakeywordONE{thm}\isamarkupfalse%
\ stw{\isacharunderscore}{\kern0pt}incl{\isacharunderscore}{\kern0pt}tab%
\isanewline%
}%
\SNIP{SIGA-Paper-Statements:thm:stw-incl-tab-1}{%
\isa{\isavar{m}\ {\isasymle}\ \isavar{n}\ {\isasymLongrightarrow}\ \isaconst{sri{\isacharunderscore}{\kern0pt}incl}\ \isaconst{sri{\isacharunderscore}{\kern0pt}nlt}\ \isaconst{sri{\isacharunderscore}{\kern0pt}nR}\ {\isacharparenleft}{\kern0pt}\isaconst{stwE}\ \isavar{m}{\isacharparenright}{\kern0pt}\ \isaconst{stwAr}\ \isaconst{stwLv}\ \isaconst{stwAnte}\ {\isacharparenleft}{\kern0pt}\isaconst{stwE}\ \isavar{n}{\isacharparenright}{\kern0pt}\ \isaconst{stwAr}\ \isaconst{stwLv}\ \isaconst{stwAnte}}%
}%
\SNIP{SIGA-Paper-Statements:thm:stu-incl-tab-0}{%
\isakeywordONE{thm}\isamarkupfalse%
\ stu{\isacharunderscore}{\kern0pt}incl{\isacharunderscore}{\kern0pt}tab%
\isanewline%
}%
\SNIP{SIGA-Paper-Statements:thm:stu-incl-tab-1}{%
\isa{\isaconst{sri{\isacharunderscore}{\kern0pt}incl}\ \isaconst{sri{\isacharunderscore}{\kern0pt}nlt}\ \isaconst{sri{\isacharunderscore}{\kern0pt}nR}\ {\isacharparenleft}{\kern0pt}\isaconst{stwE}\ \isavar{n}{\isacharparenright}{\kern0pt}\ \isaconst{stwAr}\ \isaconst{stwLv}\ \isaconst{stwAnte}\ \isaconst{stuE}\ \isaconst{stwAr}\ \isaconst{stwLv}\ \isaconst{stwAnte}}%
}%
\SNIP{SIGA-Paper-Statements:thm:stu-acc-scan-0}{%
\isakeywordONE{thm}\isamarkupfalse%
\ stu{\isacharunderscore}{\kern0pt}acc{\isacharunderscore}{\kern0pt}scan%
\isanewline%
}%
\SNIP{SIGA-Paper-Statements:thm:stu-acc-scan-1}{%
\isa{{\isasymlbrakk}\isavar{k}\ {\isasymin}\ \isaconst{stuE}{\isacharsemicolon}{\kern0pt}\ \isaconst{length}\ \isavar{ns}\ {\isacharequal}{\kern0pt}\ \isaconst{stwAr}\ \isavar{k}{\isasymrbrakk}\ {\isasymLongrightarrow}\ \isaconst{sri{\isacharunderscore}{\kern0pt}ok}\ \isaconst{stuE}\ {\isacharparenleft}{\kern0pt}{\isasymlambda}\isabound{j}{\isachardot}{\kern0pt}\ \isaconst{stwLv}\ \isabound{j}\ {\isacharless}{\kern0pt}\ \isaconst{stwLv}\ \isavar{k}{\isacharparenright}{\kern0pt}\ {\isacharparenleft}{\kern0pt}\isaconst{stwAnte}\ \isavar{k}\ {\isacharparenleft}{\kern0pt}\isaconst{map}\ \isaconst{trm{\isacharunderscore}{\kern0pt}num}\ \isavar{ns}{\isacharparenright}{\kern0pt}{\isacharparenright}{\kern0pt}}%
}%
\SNIP{SIGA-Paper-Statements:thm:stw-T-ok-0}{%
\isakeywordONE{thm}\isamarkupfalse%
\ stw{\isacharunderscore}{\kern0pt}T{\isacharunderscore}{\kern0pt}ok%
\isanewline%
}%
\SNIP{SIGA-Paper-Statements:thm:stw-T-ok-1}{%
\isa{\isavar{j}\ {\isasymle}\ \isaconst{Suc}\ \isavar{n}\ {\isasymLongrightarrow}\ \isaconst{sri{\isacharunderscore}{\kern0pt}ok}\ {\isacharparenleft}{\kern0pt}\isaconst{stwE}\ \isavar{n}{\isacharparenright}{\kern0pt}\ {\isacharparenleft}{\kern0pt}{\isasymlambda}\isabound{i}{\isachardot}{\kern0pt}\ \isaconst{stwLv}\ \isabound{i}\ {\isacharless}{\kern0pt}\ \isavar{j}{\isacharparenright}{\kern0pt}\ {\isacharparenleft}{\kern0pt}\isaconst{stwT}\ \isavar{j}{\isacharparenright}{\kern0pt}}%
}%
\SNIP{SIGA-Paper-Statements:thm:stw-T-wftx-0}{%
\isakeywordONE{thm}\isamarkupfalse%
\ stw{\isacharunderscore}{\kern0pt}T{\isacharunderscore}{\kern0pt}wftx%
\isanewline%
}%
\SNIP{SIGA-Paper-Statements:thm:stw-T-wftx-1}{%
\isa{\isaconst{wftx}\ {\isacharbraceleft}{\kern0pt}{\isadigit{1}}{\isadigit{0}}{\isachardot}{\kern0pt}{\isachardot}{\kern0pt}{\isacharless}{\kern0pt}{\isadigit{1}}{\isadigit{0}}\ {\isacharplus}{\kern0pt}\ {\isadigit{2}}\ {\isacharasterisk}{\kern0pt}\ \isavar{j}{\isacharbraceright}{\kern0pt}\ {\isacharparenleft}{\kern0pt}\isaconst{stwT}\ \isavar{j}{\isacharparenright}{\kern0pt}}%
}%
\SNIP{SIGA-Paper-Statements:thm:stw-dist-0}{%
\isakeywordONE{thm}\isamarkupfalse%
\ stw{\isacharunderscore}{\kern0pt}dist%
\isanewline%
}%
\SNIP{SIGA-Paper-Statements:thm:stw-dist-1}{%
\isa{\isaconst{distinct}\ {\isacharparenleft}{\kern0pt}\isaconst{map}\ \isaconst{sp{\isacharunderscore}{\kern0pt}k}\ {\isacharparenleft}{\kern0pt}\isaconst{stwS}\ \isavar{n}{\isacharparenright}{\kern0pt}{\isacharparenright}{\kern0pt}}%
}%
\SNIP{SIGA-Paper-Statements:thm:stw-S-k-0}{%
\isakeywordONE{thm}\isamarkupfalse%
\ stw{\isacharunderscore}{\kern0pt}S{\isacharunderscore}{\kern0pt}k%
\isanewline%
}%
\SNIP{SIGA-Paper-Statements:thm:stw-S-k-1}{%
\isa{\isaconst{map}\ \isaconst{sp{\isacharunderscore}{\kern0pt}k}\ {\isacharparenleft}{\kern0pt}\isaconst{stwS}\ \isavar{n}{\isacharparenright}{\kern0pt}\ {\isacharequal}{\kern0pt}\ {\isacharbrackleft}{\kern0pt}{\isadigit{1}}{\isadigit{0}}{\isachardot}{\kern0pt}{\isachardot}{\kern0pt}{\isacharless}{\kern0pt}{\isadigit{1}}{\isadigit{0}}\ {\isacharplus}{\kern0pt}\ {\isadigit{2}}\ {\isacharasterisk}{\kern0pt}\ \isavar{n}{\isacharbrackright}{\kern0pt}}%
}%
\SNIP{SIGA-Paper-Statements:thm:c3x-AUg-acc-0}{%
\isakeywordONE{thm}\isamarkupfalse%
\ c{\isadigit{3}}x{\isacharunderscore}{\kern0pt}AUg{\isacharunderscore}{\kern0pt}acc%
\isanewline%
}%
\SNIP{SIGA-Paper-Statements:thm:c3x-AUg-acc-1}{%
\isa{{\isasymlbrakk}{\isasymforall}\isabound{k}{\isasymin}\isaconst{set}\ \isavar{ks}{\isachardot}{\kern0pt}\ {\isadigit{1}}{\isadigit{0}}\ {\isasymle}\ \isabound{k}{\isacharsemicolon}{\kern0pt}\ \isaconst{wftx}\ {\isacharparenleft}{\kern0pt}\isaconst{set}\ \isavar{ks}{\isacharparenright}{\kern0pt}\ \isavar{T}{\isacharsemicolon}{\kern0pt}\ \isavar{{\isasymGamma}}\ {\isasymturnstile}\ \isavar{w}\ \isactrlbold N{\isasymrbrakk}\ {\isasymLongrightarrow}\ \isavar{{\isasymGamma}}\ {\isasymturnstile}\ \isaconst{cmp}\ {\isacharparenleft}{\kern0pt}\isaconst{wftXdIdx}\ {\isacharparenleft}{\kern0pt}\isaconst{miG}\ {\isacharparenleft}{\kern0pt}\isaconst{finMemIdx}\ \isavar{ks}{\isacharparenright}{\kern0pt}{\isacharparenright}{\kern0pt}{\isacharparenright}{\kern0pt}\ \isactrlbold {\isasymcdot}\ \isactrlbold {\isadigit{0}}\ \isactrlbold {\isasymcdot}\ \isaconst{c{\isadigit{3}}x{\isacharunderscore}{\kern0pt}AUg}\ \isavar{T}\ {\isacharbrackleft}{\kern0pt}\isavar{w}{\isacharbrackright}{\kern0pt}\ \isactrlbold {\isasymnoteq}\ \isactrlbold {\isadigit{0}}}%
}%
\SNIP{SIGA-Paper-Statements:thm:c3x-AUHg-acc-0}{%
\isakeywordONE{thm}\isamarkupfalse%
\ c{\isadigit{3}}x{\isacharunderscore}{\kern0pt}AUHg{\isacharunderscore}{\kern0pt}acc%
\isanewline%
}%
\SNIP{SIGA-Paper-Statements:thm:c3x-AUHg-acc-1}{%
\isa{{\isasymlbrakk}{\isasymforall}\isabound{k}{\isasymin}\isaconst{set}\ \isavar{ks}{\isachardot}{\kern0pt}\ {\isadigit{1}}{\isadigit{0}}\ {\isasymle}\ \isabound{k}{\isacharsemicolon}{\kern0pt}\ \isaconst{wftx}\ {\isacharparenleft}{\kern0pt}\isaconst{set}\ \isavar{ks}{\isacharparenright}{\kern0pt}\ \isavar{T}{\isacharsemicolon}{\kern0pt}\ \isavar{{\isasymGamma}}\ {\isasymturnstile}\ \isavar{w{\isadigit{1}}{\isachardot}{\kern0pt}{\isadigit{0}}}\ \isactrlbold N{\isacharsemicolon}{\kern0pt}\ \isavar{{\isasymGamma}}\ {\isasymturnstile}\ \isavar{w{\isadigit{2}}{\isachardot}{\kern0pt}{\isadigit{0}}}\ \isactrlbold N{\isasymrbrakk}\ {\isasymLongrightarrow}\ \isavar{{\isasymGamma}}\ {\isasymturnstile}\ \isaconst{cmp}\ {\isacharparenleft}{\kern0pt}\isaconst{wftXdIdx}\ {\isacharparenleft}{\kern0pt}\isaconst{miG}\ {\isacharparenleft}{\kern0pt}\isaconst{finMemIdx}\ \isavar{ks}{\isacharparenright}{\kern0pt}{\isacharparenright}{\kern0pt}{\isacharparenright}{\kern0pt}\ \isactrlbold {\isasymcdot}\ \isactrlbold {\isadigit{0}}\ \isactrlbold {\isasymcdot}\ \isaconst{c{\isadigit{3}}x{\isacharunderscore}{\kern0pt}AUHg}\ \isavar{T}\ {\isacharbrackleft}{\kern0pt}\isavar{w{\isadigit{1}}{\isachardot}{\kern0pt}{\isadigit{0}}}{\isacharcomma}{\kern0pt}\ \isavar{w{\isadigit{2}}{\isachardot}{\kern0pt}{\isadigit{0}}}{\isacharbrackright}{\kern0pt}\ \isactrlbold {\isasymnoteq}\ \isactrlbold {\isadigit{0}}}%
}%
\SNIP{SIGA-Paper-Statements:thm:c3xTr-Nil-0}{%
\isakeywordONE{thm}\isamarkupfalse%
\ c{\isadigit{3}}xTr{\isacharunderscore}{\kern0pt}Nil%
\isanewline%
}%
\SNIP{SIGA-Paper-Statements:thm:c3xTr-Nil-1}{%
\isa{\isaconst{c{\isadigit{3}}xTr}\ {\isacharbrackleft}{\kern0pt}{\isacharbrackright}{\kern0pt}\ {\isacharequal}{\kern0pt}\ \isaconst{trmTr}}%
}%
\SNIP{SIGA-Paper-Statements:context:c3x-cnvG+1-0}{%
\isakeywordONE{context}\isamarkupfalse%
\ c{\isadigit{3}}x{\isacharunderscore}{\kern0pt}cnvG%
}%
\SNIP{SIGA-Paper-Statements:thm:cvg-motive-0}{%
\isakeywordONE{thm}\isamarkupfalse%
\ cvg{\isacharunderscore}{\kern0pt}motive%
\isanewline%
}%
\SNIP{SIGA-Paper-Statements:thm:cvg-motive-1}{%
\isa{{\isasymlbrakk}\isavar{{\isasymGamma}}\ {\isasymturnstile}\ \isaconst{hi{\isachardot}{\kern0pt}Tt}\ \isactrlbold {\isasymcdot}\ \isavar{j}{\isacharsemicolon}{\kern0pt}\ \isavar{{\isasymGamma}}\ {\isasymturnstile}\ \isavar{j}\ \isactrlbold N{\isacharsemicolon}{\kern0pt}\ \isaconst{wft}\ \isavar{j}{\isasymrbrakk}\ {\isasymLongrightarrow}\ \isavar{{\isasymGamma}}\ {\isasymturnstile}\ \isaconst{bsub}\ \isavar{j}\ \isaconst{cvgM}}%
}%
\SNIP{SIGA-Paper-Statements:thm:cvg-closure-0}{%
\isakeywordONE{thm}\isamarkupfalse%
\ cvg{\isacharunderscore}{\kern0pt}closure%
\isanewline%
}%
\SNIP{SIGA-Paper-Statements:thm:cvg-closure-1}{%
\isa{{\isasymlbrakk}\isaconst{wfcW}\ {\isacharparenleft}{\kern0pt}\isaconst{wftx}\ \isafree{E}{\isacharparenright}{\kern0pt}\ \isavar{{\isasymDelta}}{\isacharsemicolon}{\kern0pt}\ \isaconst{wft}\ \isavar{z}{\isacharsemicolon}{\kern0pt}\ \isavar{{\isasymDelta}}\ {\isasymturnstile}\ \isaconst{gsub}\ {\isacharparenleft}{\kern0pt}\isactrlbold {\isasymlambda}\isaconst{cvgM}{\isacharparenright}{\kern0pt}\ \isavar{z}\ \isafree{PhiH}{\isasymrbrakk}\ {\isasymLongrightarrow}\ \isavar{{\isasymDelta}}\ {\isasymturnstile}\ \isaconst{bsub}\ \isavar{z}\ \isaconst{cvgM}}%
}%
\SNIP{SIGA-Paper-Statements:context:sgf-host+6-0}{%
\isakeywordONE{context}\isamarkupfalse%
\ sgf{\isacharunderscore}{\kern0pt}host%
}%
\SNIP{SIGA-Paper-Statements:thm:cvg-cnvG-finS-0}{%
\isakeywordONE{thm}\isamarkupfalse%
\ cvg{\isacharunderscore}{\kern0pt}cnvG{\isacharunderscore}{\kern0pt}finS%
\isanewline%
}%
\SNIP{SIGA-Paper-Statements:thm:cvg-cnvG-finS-1}{%
\isa{{\isasymlbrakk}\isaconst{c{\isadigit{3}}x{\isacharunderscore}{\kern0pt}trcCG}\ \isafree{slt}\ \isafree{sR}\ \isafree{E}\ \isafree{ar}\ \isafree{lv}\ \isafree{ante}\ \isafree{bnd}\ \isavar{PhiL}\ \isavar{spsL}{\isacharsemicolon}{\kern0pt}\ \isaconst{c{\isadigit{3}}x{\isacharunderscore}{\kern0pt}trcC}\ \isafree{slt}\ \isafree{sR}\ \isafree{E}\ \isafree{ar}\ \isafree{lv}\ \isafree{ante}\ \isavar{PhiH}\ \isavar{spsH}{\isacharsemicolon}{\kern0pt}\ \isaconst{set}\ \isavar{spsL}\ {\isasymsubseteq}\ \isaconst{set}\ \isavar{spsH}{\isacharsemicolon}{\kern0pt}\ \isaconst{distinct}\ {\isacharparenleft}{\kern0pt}\isaconst{map}\ \isaconst{sp{\isacharunderscore}{\kern0pt}k}\ \isavar{spsH}{\isacharparenright}{\kern0pt}{\isacharsemicolon}{\kern0pt}\ \isaconst{set}\ \isavar{ks}\ {\isasymsubseteq}\ \isaconst{sp{\isacharunderscore}{\kern0pt}k}\ {\isacharbackquote}{\kern0pt}\ \isaconst{set}\ \isavar{spsL}{\isasymrbrakk}\ {\isasymLongrightarrow}\ \isaconst{c{\isadigit{3}}x{\isacharunderscore}{\kern0pt}cnvG}\ \isafree{slt}\ \isafree{sR}\ \isafree{E}\ \isafree{ar}\ \isafree{lv}\ \isafree{ante}\ \isafree{bnd}\ \isavar{PhiL}\ \isavar{spsL}\ \isavar{PhiH}\ \isavar{spsH}\ {\isacharparenleft}{\kern0pt}{\isacharparenleft}{\kern0pt}\isactrlbold {\isasymcdot}{\isacharparenright}{\kern0pt}\ {\isacharparenleft}{\kern0pt}\isaconst{cmp}\ {\isacharparenleft}{\kern0pt}\isaconst{wftXdIdx}\ {\isacharparenleft}{\kern0pt}\isaconst{miG}\ {\isacharparenleft}{\kern0pt}\isaconst{finMemIdx}\ \isavar{ks}{\isacharparenright}{\kern0pt}{\isacharparenright}{\kern0pt}{\isacharparenright}{\kern0pt}\ \isactrlbold {\isasymcdot}\ \isactrlbold {\isadigit{0}}{\isacharparenright}{\kern0pt}{\isacharparenright}{\kern0pt}\ {\isacharparenleft}{\kern0pt}{\isasymlambda}{\isacharunderscore}{\kern0pt}{\isachardot}{\kern0pt}\ \isactrlbold {\isadigit{0}}\ \isactrlbold {\isacharequal}{\kern0pt}\ \isactrlbold S\ \isactrlbold {\isadigit{0}}{\isacharparenright}{\kern0pt}}%
}%
\SNIP{SIGA-Paper-Statements:thm:c3x-pair-sub-0}{%
\isakeywordONE{thm}\isamarkupfalse%
\ c{\isadigit{3}}x{\isacharunderscore}{\kern0pt}pair{\isacharunderscore}{\kern0pt}sub%
\isanewline%
}%
\SNIP{SIGA-Paper-Statements:thm:c3x-pair-sub-1}{%
\isa{{\isasymlbrakk}\isaconst{c{\isadigit{3}}x{\isacharunderscore}{\kern0pt}trcCG}\ \isafree{slt}\ \isafree{sR}\ \isafree{E}\ \isafree{ar}\ \isafree{lv}\ \isafree{ante}\ \isafree{bnd}\ \isavar{PhiL}\ \isavar{spsL}{\isacharsemicolon}{\kern0pt}\ \isaconst{c{\isadigit{3}}x{\isacharunderscore}{\kern0pt}trcC}\ \isafree{slt}\ \isafree{sR}\ \isafree{E}\ \isafree{ar}\ \isafree{lv}\ \isafree{ante}\ \isavar{PhiH}\ \isavar{spsH}{\isacharsemicolon}{\kern0pt}\ \isaconst{set}\ \isavar{spsL}\ {\isasymsubseteq}\ \isaconst{set}\ \isavar{spsH}{\isasymrbrakk}\ {\isasymLongrightarrow}\ \isaconst{c{\isadigit{3}}x{\isacharunderscore}{\kern0pt}pair}\ \isafree{slt}\ \isafree{sR}\ \isafree{E}\ \isafree{ar}\ \isafree{lv}\ \isafree{ante}\ \isafree{bnd}\ \isavar{PhiL}\ \isavar{spsL}\ \isavar{PhiH}\ \isavar{spsH}}%
}%
\SNIP{SIGA-Paper-Statements:context:c3x-fkU-0}{%
\isakeywordONE{context}\isamarkupfalse%
\ c{\isadigit{3}}x{\isacharunderscore}{\kern0pt}fkU%
}%
\SNIP{SIGA-Paper-Statements:thm:c3x-ConL-gen-0}{%
\isakeywordONE{thm}\isamarkupfalse%
\ c{\isadigit{3}}x{\isacharunderscore}{\kern0pt}ConL{\isacharunderscore}{\kern0pt}gen%
\isanewline%
}%
\SNIP{SIGA-Paper-Statements:thm:c3x-ConL-gen-1}{%
\isa{{\isasymlbrakk}\isafree{Wd}\ {\isacharequal}{\kern0pt}\ \isaconst{wftXdIdx}\ \isaconst{miU}{\isacharsemicolon}{\kern0pt}\ \isafree{Gz}\ {\isacharequal}{\kern0pt}\ \isaconst{fkiGzU}{\isacharsemicolon}{\kern0pt}\ \isaconst{c{\isadigit{3}}x{\isacharunderscore}{\kern0pt}riSC}{\isacharsemicolon}{\kern0pt}\ \isaconst{c{\isadigit{3}}x{\isacharunderscore}{\kern0pt}riIN}{\isacharsemicolon}{\kern0pt}\ \isaconst{c{\isadigit{3}}x{\isacharunderscore}{\kern0pt}riCO}{\isacharsemicolon}{\kern0pt}\ \isaconst{distinct}\ {\isacharparenleft}{\kern0pt}\isaconst{map}\ \isaconst{sp{\isacharunderscore}{\kern0pt}k}\ \isafree{sps}{\isacharparenright}{\kern0pt}{\isacharsemicolon}{\kern0pt}\ {\isasymAnd}\isabound{d}{\isachardot}{\kern0pt}\ \isafree{sT}\ \isabound{d}\ {\isacharequal}{\kern0pt}\ \isabound{d}\ \isactrlbold N{\isasymrbrakk}\ {\isasymLongrightarrow}\ {\isasymemptyset}\ {\isasymturnstile}\ \isactrlbold A\ \isactrlbold {\isasymcdot}\ {\isacharparenleft}{\kern0pt}\isactrlbold {\isasymlambda}{\isacharparenleft}{\kern0pt}\isactrlbold {\isasymnot}\isaconst{iChkD}\ {\isacharparenleft}{\kern0pt}\isaconst{drvChkIdxG}\ {\isacharparenleft}{\kern0pt}\isaconst{hostL}\ \isafree{Mi}\ \isafree{Ar}\ \isafree{Tm}\ {\isacharparenleft}{\kern0pt}\isaconst{hostLx}\ \isafree{Mi}\ {\isacharparenleft}{\kern0pt}\isaconst{chkGfixXIdx}\ {\isacharparenleft}{\kern0pt}\isaconst{miG}\ \isafree{Mi}{\isacharparenright}{\kern0pt}\ \isafree{Ar}\ {\isacharparenleft}{\kern0pt}\isaconst{wftXdIdx}\ {\isacharparenleft}{\kern0pt}\isaconst{miG}\ \isafree{Mi}{\isacharparenright}{\kern0pt}{\isacharparenright}{\kern0pt}{\isacharparenright}{\kern0pt}{\isacharparenright}{\kern0pt}{\isacharparenright}{\kern0pt}{\isacharparenright}{\kern0pt}\ \isactrlbold v\isactrlsub {\isadigit{0}}\ \isaconst{cEq{\isadigit{0}}{\isadigit{1}}}{\isacharparenright}{\kern0pt}{\isacharparenright}{\kern0pt}}%
}%
\SNIP{SIGA-Paper-Statements:thm:c3x-snd-hostL-0}{%
\isakeywordONE{thm}\isamarkupfalse%
\ c{\isadigit{3}}x{\isacharunderscore}{\kern0pt}snd{\isacharunderscore}{\kern0pt}hostL%
\isanewline%
}%
\SNIP{SIGA-Paper-Statements:thm:c3x-snd-hostL-1}{%
\isa{{\isasymlbrakk}\isafree{Wd}\ {\isacharequal}{\kern0pt}\ \isaconst{wftXdIdx}\ \isaconst{miU}{\isacharsemicolon}{\kern0pt}\ \isaconst{ndTblWG{\isacharunderscore}{\kern0pt}U}\ \isavar{Dt}{\isacharsemicolon}{\kern0pt}\ \isaconst{c{\isadigit{3}}x{\isacharunderscore}{\kern0pt}riSC}{\isacharsemicolon}{\kern0pt}\ \isaconst{c{\isadigit{3}}x{\isacharunderscore}{\kern0pt}riIN}{\isacharsemicolon}{\kern0pt}\ \isaconst{c{\isadigit{3}}x{\isacharunderscore}{\kern0pt}riCO}{\isacharsemicolon}{\kern0pt}\ \isaconst{distinct}\ {\isacharparenleft}{\kern0pt}\isaconst{map}\ \isaconst{sp{\isacharunderscore}{\kern0pt}k}\ \isafree{sps}{\isacharparenright}{\kern0pt}{\isacharsemicolon}{\kern0pt}\ {\isasymAnd}\isabound{{\isasymTheta}}\ \isabound{z}\ \isabound{p}\ \isabound{m}\ \isabound{c}{\isachardot}{\kern0pt}\ {\isasymlbrakk}\isaconst{wfcW}\ {\isacharparenleft}{\kern0pt}\isaconst{wftx}\ \isafree{E}{\isacharparenright}{\kern0pt}\ \isabound{{\isasymTheta}}{\isacharsemicolon}{\kern0pt}\ \isaconst{wft}\ \isabound{z}{\isacharsemicolon}{\kern0pt}\ \isaconst{wft}\ \isabound{p}{\isacharsemicolon}{\kern0pt}\ \isaconst{wft}\ \isabound{m}{\isacharsemicolon}{\kern0pt}\ \isabound{{\isasymTheta}}\ {\isasymturnstile}\ \isaconst{fcAnd}\ {\isacharparenleft}{\kern0pt}\isaconst{c{\isadigit{3}}xDL}\ {\isacharparenleft}{\kern0pt}\isaconst{miG}\ \isafree{Mi}{\isacharparenright}{\kern0pt}\ \isafree{Ar}\ \isabound{z}\ \isabound{p}\ \isabound{m}{\isacharparenright}{\kern0pt}{\isacharsemicolon}{\kern0pt}\ \isaconst{c{\isadigit{3}}x{\isacharunderscore}{\kern0pt}Nw}\ \isabound{{\isasymTheta}}\ \isabound{c}{\isasymrbrakk}\ {\isasymLongrightarrow}\ \isabound{{\isasymTheta}}\ {\isasymturnstile}\ \isafree{sT}\ {\isacharparenleft}{\kern0pt}\isaconst{trP}\ \isactrlbold {\isadigit{0}}\ {\isacharparenleft}{\kern0pt}\isaconst{iSubM}\ {\isacharparenleft}{\kern0pt}\isaconst{updSubM}\ {\isacharparenleft}{\kern0pt}\isaconst{fcS{\isadigit{0}}}\ \isabound{z}\ \isabound{p}\ \isabound{c}{\isacharparenright}{\kern0pt}\ {\isacharparenleft}{\kern0pt}\isactrlbold n\isaconst{Suc}\ {\isadigit{0}}{\isacharparenright}{\kern0pt}\ {\isacharparenleft}{\kern0pt}\isaconst{fcQC}\ \isabound{z}\ \isabound{m}{\isacharparenright}{\kern0pt}{\isacharparenright}{\kern0pt}\ \isabound{p}{\isacharparenright}{\kern0pt}\ {\isacharparenleft}{\kern0pt}\isactrlbold n\isaconst{Suc}\ {\isadigit{0}}{\isacharparenright}{\kern0pt}{\isacharparenright}{\kern0pt}{\isacharsemicolon}{\kern0pt}\ \isavar{D}\ {\isasymin}\ \isaconst{set}\ {\isacharparenleft}{\kern0pt}\isaconst{hostL}\ \isafree{Mi}\ \isafree{Ar}\ \isafree{Tm}\ {\isacharparenleft}{\kern0pt}\isaconst{hostLx}\ \isafree{Mi}\ {\isacharparenleft}{\kern0pt}\isaconst{chkGfixXIdx}\ {\isacharparenleft}{\kern0pt}\isaconst{miG}\ \isafree{Mi}{\isacharparenright}{\kern0pt}\ \isafree{Ar}\ {\isacharparenleft}{\kern0pt}\isaconst{wftXdIdx}\ {\isacharparenleft}{\kern0pt}\isaconst{miG}\ \isafree{Mi}{\isacharparenright}{\kern0pt}{\isacharparenright}{\kern0pt}{\isacharparenright}{\kern0pt}{\isacharparenright}{\kern0pt}{\isacharparenright}{\kern0pt}{\isasymrbrakk}\ {\isasymLongrightarrow}\ \isaconst{c{\isadigit{3}}xSnd}\ \isavar{Dt}\ \isavar{D}}%
}%
\SNIP{SIGA-Paper-Statements:thm:c3x-snd-hostLI-0}{%
\isakeywordONE{thm}\isamarkupfalse%
\ c{\isadigit{3}}x{\isacharunderscore}{\kern0pt}snd{\isacharunderscore}{\kern0pt}hostLI%
\isanewline%
}%
\SNIP{SIGA-Paper-Statements:thm:c3x-snd-hostLI-1}{%
\isa{{\isasymlbrakk}\isafree{Wd}\ {\isacharequal}{\kern0pt}\ \isaconst{wftXdIdx}\ \isaconst{miU}{\isacharsemicolon}{\kern0pt}\ \isaconst{ndTblWG{\isacharunderscore}{\kern0pt}U}\ \isavar{Dt}{\isacharsemicolon}{\kern0pt}\ \isaconst{c{\isadigit{3}}x{\isacharunderscore}{\kern0pt}riSC}{\isacharsemicolon}{\kern0pt}\ \isaconst{c{\isadigit{3}}x{\isacharunderscore}{\kern0pt}riIN}{\isacharsemicolon}{\kern0pt}\ \isaconst{distinct}\ {\isacharparenleft}{\kern0pt}\isaconst{map}\ \isaconst{sp{\isacharunderscore}{\kern0pt}k}\ \isafree{sps}{\isacharparenright}{\kern0pt}{\isacharsemicolon}{\kern0pt}\ {\isasymAnd}\isabound{{\isasymTheta}}\ \isabound{z}\ \isabound{p}\ \isabound{m}\ \isabound{c}{\isachardot}{\kern0pt}\ {\isasymlbrakk}\isaconst{wfcW}\ {\isacharparenleft}{\kern0pt}\isaconst{wftx}\ \isafree{E}{\isacharparenright}{\kern0pt}\ \isabound{{\isasymTheta}}{\isacharsemicolon}{\kern0pt}\ \isaconst{wft}\ \isabound{z}{\isacharsemicolon}{\kern0pt}\ \isaconst{wft}\ \isabound{p}{\isacharsemicolon}{\kern0pt}\ \isaconst{wft}\ \isabound{m}{\isacharsemicolon}{\kern0pt}\ \isabound{{\isasymTheta}}\ {\isasymturnstile}\ \isaconst{fcAnd}\ {\isacharparenleft}{\kern0pt}\isaconst{c{\isadigit{3}}xDL}\ {\isacharparenleft}{\kern0pt}\isaconst{miG}\ \isafree{Mi}{\isacharparenright}{\kern0pt}\ \isafree{Ar}\ \isabound{z}\ \isabound{p}\ \isabound{m}{\isacharparenright}{\kern0pt}{\isacharsemicolon}{\kern0pt}\ \isaconst{c{\isadigit{3}}x{\isacharunderscore}{\kern0pt}Nw}\ \isabound{{\isasymTheta}}\ \isabound{c}{\isasymrbrakk}\ {\isasymLongrightarrow}\ \isabound{{\isasymTheta}}\ {\isasymturnstile}\ \isafree{sT}\ {\isacharparenleft}{\kern0pt}\isaconst{trP}\ \isactrlbold {\isadigit{0}}\ {\isacharparenleft}{\kern0pt}\isaconst{iSubM}\ {\isacharparenleft}{\kern0pt}\isaconst{updSubM}\ {\isacharparenleft}{\kern0pt}\isaconst{fcS{\isadigit{0}}}\ \isabound{z}\ \isabound{p}\ \isabound{c}{\isacharparenright}{\kern0pt}\ {\isacharparenleft}{\kern0pt}\isactrlbold n\isaconst{Suc}\ {\isadigit{0}}{\isacharparenright}{\kern0pt}\ {\isacharparenleft}{\kern0pt}\isaconst{fcQC}\ \isabound{z}\ \isabound{m}{\isacharparenright}{\kern0pt}{\isacharparenright}{\kern0pt}\ \isabound{p}{\isacharparenright}{\kern0pt}\ {\isacharparenleft}{\kern0pt}\isactrlbold n\isaconst{Suc}\ {\isadigit{0}}{\isacharparenright}{\kern0pt}{\isacharparenright}{\kern0pt}{\isacharsemicolon}{\kern0pt}\ \isavar{D}\ {\isasymin}\ \isaconst{set}\ {\isacharparenleft}{\kern0pt}\isaconst{c{\isadigit{3}}xHostLI}\ \isafree{Mi}\ \isafree{Ar}\ \isafree{Tm}\ {\isacharparenleft}{\kern0pt}\isaconst{hostLx}\ \isafree{Mi}\ {\isacharparenleft}{\kern0pt}\isaconst{chkGfixXIdx}\ {\isacharparenleft}{\kern0pt}\isaconst{miG}\ \isafree{Mi}{\isacharparenright}{\kern0pt}\ \isafree{Ar}\ {\isacharparenleft}{\kern0pt}\isaconst{wftXdIdx}\ {\isacharparenleft}{\kern0pt}\isaconst{miG}\ \isafree{Mi}{\isacharparenright}{\kern0pt}{\isacharparenright}{\kern0pt}{\isacharparenright}{\kern0pt}{\isacharparenright}{\kern0pt}{\isacharparenright}{\kern0pt}{\isasymrbrakk}\ {\isasymLongrightarrow}\ \isaconst{c{\isadigit{3}}xSnd}\ \isavar{Dt}\ \isavar{D}}%
}%
\SNIP{SIGA-Paper-Statements:context:c3x-fkS-0}{%
\isakeywordONE{context}\isamarkupfalse%
\ c{\isadigit{3}}x{\isacharunderscore}{\kern0pt}fkS%
}%
\SNIP{SIGA-Paper-Statements:thm:c3x-snd-sriI-0}{%
\isakeywordONE{thm}\isamarkupfalse%
\ c{\isadigit{3}}x{\isacharunderscore}{\kern0pt}snd{\isacharunderscore}{\kern0pt}sriI%
\isanewline%
}%
\SNIP{SIGA-Paper-Statements:thm:c3x-snd-sriI-1}{%
\isa{{\isasymlbrakk}\isaconst{ndTblWG{\isacharunderscore}{\kern0pt}U}\ \isavar{Dt}{\isacharsemicolon}{\kern0pt}\ \isaconst{c{\isadigit{3}}x{\isacharunderscore}{\kern0pt}riSC}{\isacharsemicolon}{\kern0pt}\ \isaconst{c{\isadigit{3}}x{\isacharunderscore}{\kern0pt}riIN}{\isasymrbrakk}\ {\isasymLongrightarrow}\ \isaconst{c{\isadigit{3}}xSnd}\ \isavar{Dt}\ {\isacharparenleft}{\kern0pt}\isaconst{chkSriIIdx}\ \isafree{Mi}\ \isafree{Ar}\ \isafree{Tm}{\isacharparenright}{\kern0pt}}%
}%
\SNIP{SIGA-Paper-Statements:thm:c3x-snd-sriE-0}{%
\isakeywordONE{thm}\isamarkupfalse%
\ c{\isadigit{3}}x{\isacharunderscore}{\kern0pt}snd{\isacharunderscore}{\kern0pt}sriE%
\isanewline%
}%
\SNIP{SIGA-Paper-Statements:thm:c3x-snd-sriE-1}{%
\isa{{\isasymlbrakk}\isaconst{ndTblWG{\isacharunderscore}{\kern0pt}U}\ \isavar{Dt}{\isacharsemicolon}{\kern0pt}\ \isaconst{c{\isadigit{3}}x{\isacharunderscore}{\kern0pt}riCO}{\isacharsemicolon}{\kern0pt}\ \isaconst{distinct}\ {\isacharparenleft}{\kern0pt}\isaconst{map}\ \isaconst{sp{\isacharunderscore}{\kern0pt}k}\ \isafree{sps}{\isacharparenright}{\kern0pt}{\isasymrbrakk}\ {\isasymLongrightarrow}\ \isaconst{c{\isadigit{3}}xSnd}\ \isavar{Dt}\ {\isacharparenleft}{\kern0pt}\isaconst{chkSriEIdx}\ \isafree{Mi}\ \isafree{Ar}\ \isafree{Tm}{\isacharparenright}{\kern0pt}}%
}%
\SNIP{SIGA-Paper-Statements:context:c3x-pair-0}{%
\isakeywordONE{context}\isamarkupfalse%
\ c{\isadigit{3}}x{\isacharunderscore}{\kern0pt}pair%
}%
\SNIP{SIGA-Paper-Statements:thm:c3x-incl-0}{%
\isakeywordONE{thm}\isamarkupfalse%
\ c{\isadigit{3}}x{\isacharunderscore}{\kern0pt}incl%
\isanewline%
}%
\SNIP{SIGA-Paper-Statements:thm:c3x-incl-1}{%
\isa{{\isasymlbrakk}\isavar{{\isasymGamma}}\ {\isasymturnstile}\ \isaconst{lo{\isachardot}{\kern0pt}Tt}\ \isactrlbold {\isasymcdot}\ \isavar{j}{\isacharsemicolon}{\kern0pt}\ \isavar{{\isasymGamma}}\ {\isasymturnstile}\ \isavar{j}\ \isactrlbold N{\isacharsemicolon}{\kern0pt}\ \isaconst{wft}\ \isavar{j}{\isasymrbrakk}\ {\isasymLongrightarrow}\ \isavar{{\isasymGamma}}\ {\isasymturnstile}\ \isaconst{hi{\isachardot}{\kern0pt}Tt}\ \isactrlbold {\isasymcdot}\ \isavar{j}}%
}%
\SNIP{SIGA-Paper-Statements:context:c3x-trc+1-0}{%
\isakeywordONE{context}\isamarkupfalse%
\ c{\isadigit{3}}x{\isacharunderscore}{\kern0pt}trc%
}%
\SNIP{SIGA-Paper-Statements:thm:c3x-NA-spT-0}{%
\isakeywordONE{thm}\isamarkupfalse%
\ c{\isadigit{3}}x{\isacharunderscore}{\kern0pt}NA{\isacharunderscore}{\kern0pt}spT%
\isanewline%
}%
\SNIP{SIGA-Paper-Statements:thm:c3x-NA-spT-1}{%
\isa{{\isasymlbrakk}\isavar{sp}\ {\isasymin}\ \isaconst{set}\ {\isacharparenleft}{\kern0pt}\isaconst{c{\isadigit{3}}x{\isacharunderscore}{\kern0pt}spT}\ \isavar{T}\ \isavar{kU}\ \isavar{kUH}{\isacharparenright}{\kern0pt}{\isacharsemicolon}{\kern0pt}\ \isaconst{kar{\isadigit{2}}}\ \isavar{T}{\isacharsemicolon}{\kern0pt}\ \isaconst{Syntax{\isacharunderscore}{\kern0pt}Term{\isachardot}{\kern0pt}closed}\ \isavar{T}{\isacharsemicolon}{\kern0pt}\ \isafree{ante}\ \isavar{kU}\ {\isacharbrackleft}{\kern0pt}\isactrlbold v\isactrlsub {\isadigit{0}}{\isacharbrackright}{\kern0pt}\ {\isacharequal}{\kern0pt}\ \isavar{T}\ \isactrlbold {\isasymcdot}\ \isactrlbold v\isactrlsub {\isadigit{0}}{\isacharsemicolon}{\kern0pt}\ \isafree{ante}\ \isavar{kUH}\ {\isacharbrackleft}{\kern0pt}\isactrlbold v\isactrlsub {\isadigit{0}}{\isacharcomma}{\kern0pt}\ \isaconst{trmVar}\ {\isadigit{1}}{\isacharbrackright}{\kern0pt}\ {\isacharequal}{\kern0pt}\ \isaconst{HypT}\ \isavar{T}\ \isactrlbold v\isactrlsub {\isadigit{0}}\ {\isacharparenleft}{\kern0pt}\isaconst{trmVar}\ {\isadigit{1}}{\isacharparenright}{\kern0pt}{\isacharsemicolon}{\kern0pt}\ \isaconst{length}\ \isavar{ws}\ {\isacharequal}{\kern0pt}\ \isaconst{sp{\isacharunderscore}{\kern0pt}ar}\ \isavar{sp}{\isacharsemicolon}{\kern0pt}\ \isaconst{wft}\ \isavar{s}{\isacharsemicolon}{\kern0pt}\ \isavar{{\isasymGamma}}\ {\isasymturnstile}\ \isavar{s}\ \isactrlbold N{\isacharsemicolon}{\kern0pt}\ \isavar{{\isasymGamma}}\ {\isasymturnstile}\ \isaconst{sigWfGnChkU}\ \isactrlbold {\isasymcdot}\ \isavar{s}{\isacharsemicolon}{\kern0pt}\ {\isasymforall}\isabound{w}{\isasymin}\isaconst{set}\ \isavar{ws}{\isachardot}{\kern0pt}\ \isaconst{wft}\ \isabound{w}\ {\isasymand}\ \isavar{{\isasymGamma}}\ {\isasymturnstile}\ \isabound{w}\ \isactrlbold N{\isasymrbrakk}\ {\isasymLongrightarrow}\ \isavar{{\isasymGamma}}\ {\isasymturnstile}\ \isaconst{sp{\isacharunderscore}{\kern0pt}A}\ \isavar{sp}\ \isavar{ws}\ \isactrlbold {\isacharequal}{\kern0pt}\ \isaconst{iSubM}\ {\isacharparenleft}{\kern0pt}\isaconst{c{\isadigit{3}}xUpdN}\ \isavar{s}\ {\isacharparenleft}{\kern0pt}{\isasymlambda}\isabound{j}{\isachardot}{\kern0pt}\ \isaconst{trNumC}\ {\isacharparenleft}{\kern0pt}\isavar{ws}\ {\isacharbang}{\kern0pt}\ \isabound{j}{\isacharparenright}{\kern0pt}{\isacharparenright}{\kern0pt}\ {\isacharparenleft}{\kern0pt}\isaconst{sp{\isacharunderscore}{\kern0pt}ar}\ \isavar{sp}{\isacharparenright}{\kern0pt}{\isacharparenright}{\kern0pt}\ {\isacharparenleft}{\kern0pt}\isactrlbold n{\isasymlbrace}\isafree{ante}\ {\isacharparenleft}{\kern0pt}\isaconst{sp{\isacharunderscore}{\kern0pt}k}\ \isavar{sp}{\isacharparenright}{\kern0pt}\ {\isacharparenleft}{\kern0pt}\isaconst{map}\ \isaconst{trmVar}\ {\isacharbrackleft}{\kern0pt}{\isadigit{0}}{\isachardot}{\kern0pt}{\isachardot}{\kern0pt}{\isacharless}{\kern0pt}\isaconst{sp{\isacharunderscore}{\kern0pt}ar}\ \isavar{sp}{\isacharbrackright}{\kern0pt}{\isacharparenright}{\kern0pt}{\isasymrbrace}{\isacharparenright}{\kern0pt}}%
}%
\SNIP{SIGA-Paper-Statements:thm:c3x-riCO-split-0}{%
\isakeywordONE{thm}\isamarkupfalse%
\ c{\isadigit{3}}x{\isacharunderscore}{\kern0pt}riCO{\isacharunderscore}{\kern0pt}split%
\isanewline%
}%
\SNIP{SIGA-Paper-Statements:thm:c3x-riCO-split-1}{%
\isa{\isaconst{c{\isadigit{3}}x{\isacharunderscore}{\kern0pt}riCO}\ {\isacharequal}{\kern0pt}\ \isaconst{Ball}\ {\isacharparenleft}{\kern0pt}\isaconst{set}\ \isafree{sps}{\isacharparenright}{\kern0pt}\ \isaconst{c{\isadigit{3}}x{\isacharunderscore}{\kern0pt}riCOsp}}%
}%
\SNIP{SIGA-Paper-Statements:context:c3x-trcCG-0}{%
\isakeywordONE{context}\isamarkupfalse%
\ c{\isadigit{3}}x{\isacharunderscore}{\kern0pt}trcCG%
}%
\SNIP{SIGA-Paper-Statements:thm:cvg-riCOsp-spT-0}{%
\isakeywordONE{thm}\isamarkupfalse%
\ cvg{\isacharunderscore}{\kern0pt}riCOsp{\isacharunderscore}{\kern0pt}spT%
\isanewline%
}%
\SNIP{SIGA-Paper-Statements:thm:cvg-riCOsp-spT-1}{%
\isa{{\isasymlbrakk}\isaconst{c{\isadigit{3}}x{\isacharunderscore}{\kern0pt}trcCG}\ \isafree{slt}\ \isafree{sR}\ \isafree{E}\ \isafree{ar}\ \isafree{lv}\ \isafree{ante}\ \isafree{bnd}\ \isavar{PhiL}\ \isavar{spsL}{\isacharsemicolon}{\kern0pt}\ \isaconst{set}\ \isavar{spsL}\ {\isasymsubseteq}\ \isaconst{set}\ \isafree{sps}{\isacharsemicolon}{\kern0pt}\ \isaconst{distinct}\ {\isacharparenleft}{\kern0pt}\isaconst{map}\ \isaconst{sp{\isacharunderscore}{\kern0pt}k}\ \isafree{sps}{\isacharparenright}{\kern0pt}{\isacharsemicolon}{\kern0pt}\ \isaconst{set}\ \isavar{ks}\ {\isasymsubseteq}\ \isaconst{sp{\isacharunderscore}{\kern0pt}k}\ {\isacharbackquote}{\kern0pt}\ \isaconst{set}\ \isavar{spsL}{\isacharsemicolon}{\kern0pt}\ {\isasymforall}\isabound{k}{\isasymin}\isaconst{set}\ \isavar{ks}{\isachardot}{\kern0pt}\ {\isadigit{1}}{\isadigit{0}}\ {\isasymle}\ \isabound{k}{\isacharsemicolon}{\kern0pt}\ \isaconst{wftx}\ {\isacharparenleft}{\kern0pt}\isaconst{set}\ \isavar{ks}{\isacharparenright}{\kern0pt}\ \isavar{T}{\isacharsemicolon}{\kern0pt}\ {\isasymAnd}\isabound{d}{\isachardot}{\kern0pt}\ \isafree{ante}\ \isavar{kU}\ {\isacharbrackleft}{\kern0pt}\isabound{d}{\isacharbrackright}{\kern0pt}\ {\isacharequal}{\kern0pt}\ \isaconst{trmGfix}\ \isavar{PhiL}\ \isactrlbold {\isasymcdot}\ \isabound{d}{\isacharsemicolon}{\kern0pt}\ \isavar{sp}\ {\isasymin}\ \isaconst{set}\ {\isacharparenleft}{\kern0pt}\isaconst{c{\isadigit{3}}x{\isacharunderscore}{\kern0pt}spT}\ \isavar{T}\ \isavar{kU}\ \isavar{kH}{\isacharparenright}{\kern0pt}{\isasymrbrakk}\ {\isasymLongrightarrow}\ \isaconst{c{\isadigit{3}}x{\isacharunderscore}{\kern0pt}riCOsp}\ \isavar{sp}}%
}%
\SNIP{SIGA-Paper-Statements:context:c3x-tr-0}{%
\isakeywordONE{context}\isamarkupfalse%
\ c{\isadigit{3}}x{\isacharunderscore}{\kern0pt}tr%
}%
\SNIP{SIGA-Paper-Statements:thm:c3x-tr-ind-0}{%
\isakeywordONE{thm}\isamarkupfalse%
\ c{\isadigit{3}}x{\isacharunderscore}{\kern0pt}tr{\isacharunderscore}{\kern0pt}ind%
\isanewline%
}%
\SNIP{SIGA-Paper-Statements:thm:c3x-tr-ind-1}{%
\isa{{\isasymlbrakk}\isaconst{wfcW}\ {\isacharparenleft}{\kern0pt}\isaconst{wftx}\ \isafree{E}{\isacharparenright}{\kern0pt}\ \isavar{{\isasymGamma}}{\isacharsemicolon}{\kern0pt}\ \isaconst{wftx}\ \isafree{E}\ \isavar{c}{\isacharsemicolon}{\kern0pt}\ \isavar{{\isasymGamma}}\ {\isasymturnstile}\ \isaconst{Tt}\ \isactrlbold {\isasymcdot}\ \isavar{x}{\isacharsemicolon}{\kern0pt}\ \isavar{{\isasymGamma}}\ {\isasymturnstile}\ \isavar{x}\ \isactrlbold N{\isacharsemicolon}{\kern0pt}\ {\isasymAnd}\isabound{{\isasymDelta}}\ \isabound{z}{\isachardot}{\kern0pt}\ {\isasymlbrakk}\isaconst{wfcW}\ {\isacharparenleft}{\kern0pt}\isaconst{wftx}\ \isafree{E}{\isacharparenright}{\kern0pt}\ \isabound{{\isasymDelta}}{\isacharsemicolon}{\kern0pt}\ {\isasymAnd}\isabound{{\isasymphi}}{\isachardot}{\kern0pt}\ \isavar{{\isasymGamma}}\ {\isasymturnstile}\ \isabound{{\isasymphi}}\ {\isasymLongrightarrow}\ \isabound{{\isasymDelta}}\ {\isasymturnstile}\ \isabound{{\isasymphi}}{\isacharsemicolon}{\kern0pt}\ \isaconst{wft}\ \isabound{z}{\isacharsemicolon}{\kern0pt}\ \isabound{{\isasymDelta}}\ {\isasymturnstile}\ \isabound{z}\ \isactrlbold N{\isacharsemicolon}{\kern0pt}\ \isabound{{\isasymDelta}}\ {\isasymturnstile}\ \isaconst{gsub}\ {\isacharparenleft}{\kern0pt}\isactrlbold {\isasymlambda}\isavar{c}{\isacharparenright}{\kern0pt}\ \isabound{z}\ \isafree{Phi}{\isasymrbrakk}\ {\isasymLongrightarrow}\ \isabound{{\isasymDelta}}\ {\isasymturnstile}\ \isaconst{bsub}\ \isabound{z}\ \isavar{c}{\isasymrbrakk}\ {\isasymLongrightarrow}\ \isavar{{\isasymGamma}}\ {\isasymturnstile}\ \isaconst{bsub}\ \isavar{x}\ \isavar{c}}%
}%
\SNIP{SIGA-Paper-Statements:context:rga+51-0}{%
\isakeywordONE{context}\isamarkupfalse%
\ rga%
}%
\SNIP{SIGA-Paper-Statements:thm:lvp-lvl-0}{%
\isakeywordONE{thm}\isamarkupfalse%
\ lvp{\isacharunderscore}{\kern0pt}lvl%
\isanewline%
}%
\SNIP{SIGA-Paper-Statements:thm:lvp-lvl-1}{%
\isa{\isaconst{lvnOK}\ \isavar{bd}\ \isavar{n}\ {\isasymLongrightarrow}\ \isaconst{lvpTINP}\ \isavar{bd}\ \isavar{n}\ {\isasymand}\ {\isacharparenleft}{\kern0pt}{\isasymforall}\isabound{i}{\isachardot}{\kern0pt}\ \isaconst{lvnOK}\ \isavar{bd}\ \isabound{i}\ {\isasymlongrightarrow}\ \isaconst{lvpTOUTP}\ \isavar{bd}\ \isavar{n}\ \isabound{i}{\isacharparenright}{\kern0pt}}%
}%
\SNIP{SIGA-Paper-Statements:thm:lvn-incl-tab-0}{%
\isakeywordONE{thm}\isamarkupfalse%
\ lvn{\isacharunderscore}{\kern0pt}incl{\isacharunderscore}{\kern0pt}tab%
\isanewline%
}%
\SNIP{SIGA-Paper-Statements:thm:lvn-incl-tab-1}{%
\isa{{\isasymlbrakk}\isaconst{Syntax{\isacharunderscore}{\kern0pt}Term{\isachardot}{\kern0pt}closed}\ \isavar{KU}{\isacharsemicolon}{\kern0pt}\ \isaconst{Syntax{\isacharunderscore}{\kern0pt}Term{\isachardot}{\kern0pt}closed}\ \isavar{KH}{\isacharsemicolon}{\kern0pt}\ \isaconst{wft}\ \isavar{KU}{\isacharsemicolon}{\kern0pt}\ \isaconst{wft}\ \isavar{KH}{\isacharsemicolon}{\kern0pt}\ \isavar{a}\ {\isasymle}\ \isavar{b}{\isacharsemicolon}{\kern0pt}\ \isaconst{prf{\isacharunderscore}{\kern0pt}derives{\isachardot}{\kern0pt}entails}\ {\isacharparenleft}{\kern0pt}\isaconst{sri{\isacharunderscore}{\kern0pt}host{\isachardot}{\kern0pt}sri{\isacharunderscore}{\kern0pt}derives}\ {\isacharbraceleft}{\kern0pt}{\isadigit{1}}{\isadigit{0}}{\isacharcomma}{\kern0pt}\ {\isadigit{1}}{\isadigit{1}}{\isacharbraceright}{\kern0pt}\ \isaconst{lvnAr}\ {\isacharparenleft}{\kern0pt}\isaconst{lvnAnte}\ \isavar{KU}\ \isavar{KH}{\isacharparenright}{\kern0pt}\ {\isacharparenleft}{\kern0pt}\isaconst{sri{\isacharunderscore}{\kern0pt}tab{\isachardot}{\kern0pt}sgf{\isacharunderscore}{\kern0pt}gfix}\ {\isacharbraceleft}{\kern0pt}{\isadigit{1}}{\isadigit{0}}{\isacharcomma}{\kern0pt}\ {\isadigit{1}}{\isadigit{1}}{\isacharbraceright}{\kern0pt}\ \isaconst{lvnAr}{\isacharparenright}{\kern0pt}\ \isavar{bd}{\isacharparenright}{\kern0pt}\ \isavar{{\isasymGamma}}\ {\isacharparenleft}{\kern0pt}\isaconst{lvnT}\ \isavar{KU}\ \isavar{KH}\ \isavar{a}\ \isactrlbold {\isasymcdot}\ \isavar{j}{\isacharparenright}{\kern0pt}{\isacharsemicolon}{\kern0pt}\ \isaconst{prf{\isacharunderscore}{\kern0pt}derives{\isachardot}{\kern0pt}entails}\ {\isacharparenleft}{\kern0pt}\isaconst{sri{\isacharunderscore}{\kern0pt}host{\isachardot}{\kern0pt}sri{\isacharunderscore}{\kern0pt}derives}\ {\isacharbraceleft}{\kern0pt}{\isadigit{1}}{\isadigit{0}}{\isacharcomma}{\kern0pt}\ {\isadigit{1}}{\isadigit{1}}{\isacharbraceright}{\kern0pt}\ \isaconst{lvnAr}\ {\isacharparenleft}{\kern0pt}\isaconst{lvnAnte}\ \isavar{KU}\ \isavar{KH}{\isacharparenright}{\kern0pt}\ {\isacharparenleft}{\kern0pt}\isaconst{sri{\isacharunderscore}{\kern0pt}tab{\isachardot}{\kern0pt}sgf{\isacharunderscore}{\kern0pt}gfix}\ {\isacharbraceleft}{\kern0pt}{\isadigit{1}}{\isadigit{0}}{\isacharcomma}{\kern0pt}\ {\isadigit{1}}{\isadigit{1}}{\isacharbraceright}{\kern0pt}\ \isaconst{lvnAr}{\isacharparenright}{\kern0pt}\ \isavar{bd}{\isacharparenright}{\kern0pt}\ \isavar{{\isasymGamma}}\ {\isacharparenleft}{\kern0pt}\isavar{j}\ \isactrlbold N{\isacharparenright}{\kern0pt}{\isacharsemicolon}{\kern0pt}\ \isaconst{wft}\ \isavar{j}{\isacharsemicolon}{\kern0pt}\ {\isasymAnd}\isabound{{\isasymDelta}}\ \isabound{u}\ \isabound{vs}\ \isabound{m}{\isachardot}{\kern0pt}\ {\isasymlbrakk}\isabound{m}\ {\isasymle}\ \isavar{b}{\isacharsemicolon}{\kern0pt}\ \isaconst{prf{\isacharunderscore}{\kern0pt}derives{\isachardot}{\kern0pt}entails}\ {\isacharparenleft}{\kern0pt}\isaconst{sri{\isacharunderscore}{\kern0pt}host{\isachardot}{\kern0pt}sri{\isacharunderscore}{\kern0pt}derives}\ {\isacharbraceleft}{\kern0pt}{\isadigit{1}}{\isadigit{0}}{\isacharcomma}{\kern0pt}\ {\isadigit{1}}{\isadigit{1}}{\isacharbraceright}{\kern0pt}\ \isaconst{lvnAr}\ {\isacharparenleft}{\kern0pt}\isaconst{lvnAnte}\ \isavar{KU}\ \isavar{KH}{\isacharparenright}{\kern0pt}\ {\isacharparenleft}{\kern0pt}\isaconst{sri{\isacharunderscore}{\kern0pt}tab{\isachardot}{\kern0pt}sgf{\isacharunderscore}{\kern0pt}gfix}\ {\isacharbraceleft}{\kern0pt}{\isadigit{1}}{\isadigit{0}}{\isacharcomma}{\kern0pt}\ {\isadigit{1}}{\isadigit{1}}{\isacharbraceright}{\kern0pt}\ \isaconst{lvnAr}{\isacharparenright}{\kern0pt}\ \isavar{bd}{\isacharparenright}{\kern0pt}\ \isabound{{\isasymDelta}}\ {\isacharparenleft}{\kern0pt}\isabound{u}\ \isactrlbold N{\isacharparenright}{\kern0pt}{\isacharsemicolon}{\kern0pt}\ \isaconst{prf{\isacharunderscore}{\kern0pt}derives{\isachardot}{\kern0pt}entails}\ {\isacharparenleft}{\kern0pt}\isaconst{sri{\isacharunderscore}{\kern0pt}host{\isachardot}{\kern0pt}sri{\isacharunderscore}{\kern0pt}derives}\ {\isacharbraceleft}{\kern0pt}{\isadigit{1}}{\isadigit{0}}{\isacharcomma}{\kern0pt}\ {\isadigit{1}}{\isadigit{1}}{\isacharbraceright}{\kern0pt}\ \isaconst{lvnAr}\ {\isacharparenleft}{\kern0pt}\isaconst{lvnAnte}\ \isavar{KU}\ \isavar{KH}{\isacharparenright}{\kern0pt}\ {\isacharparenleft}{\kern0pt}\isaconst{sri{\isacharunderscore}{\kern0pt}tab{\isachardot}{\kern0pt}sgf{\isacharunderscore}{\kern0pt}gfix}\ {\isacharbraceleft}{\kern0pt}{\isadigit{1}}{\isadigit{0}}{\isacharcomma}{\kern0pt}\ {\isadigit{1}}{\isadigit{1}}{\isacharbraceright}{\kern0pt}\ \isaconst{lvnAr}{\isacharparenright}{\kern0pt}\ \isavar{bd}{\isacharparenright}{\kern0pt}\ \isabound{{\isasymDelta}}\ {\isacharparenleft}{\kern0pt}\isaconst{sri{\isacharunderscore}{\kern0pt}ltR}\ \isactrlbold {\isasymcdot}\ \isabound{u}\ \isactrlbold {\isasymcdot}\ {\isacharparenleft}{\kern0pt}\isactrlbold n\isabound{m}{\isacharparenright}{\kern0pt}{\isacharparenright}{\kern0pt}{\isasymrbrakk}\ {\isasymLongrightarrow}\ {\isasymforall}\isabound{{\isasymphi}}{\isasymin}\isaconst{set}\ {\isacharparenleft}{\kern0pt}\isavar{bd}\ {\isadigit{1}}{\isadigit{0}}\ {\isacharparenleft}{\kern0pt}\isabound{u}\ {\isacharhash}{\kern0pt}\ \isabound{vs}{\isacharparenright}{\kern0pt}{\isacharparenright}{\kern0pt}{\isachardot}{\kern0pt}\ \isaconst{prf{\isacharunderscore}{\kern0pt}derives{\isachardot}{\kern0pt}entails}\ {\isacharparenleft}{\kern0pt}\isaconst{sri{\isacharunderscore}{\kern0pt}host{\isachardot}{\kern0pt}sri{\isacharunderscore}{\kern0pt}derives}\ {\isacharbraceleft}{\kern0pt}{\isadigit{1}}{\isadigit{0}}{\isacharcomma}{\kern0pt}\ {\isadigit{1}}{\isadigit{1}}{\isacharbraceright}{\kern0pt}\ \isaconst{lvnAr}\ {\isacharparenleft}{\kern0pt}\isaconst{lvnAnte}\ \isavar{KU}\ \isavar{KH}{\isacharparenright}{\kern0pt}\ {\isacharparenleft}{\kern0pt}\isaconst{sri{\isacharunderscore}{\kern0pt}tab{\isachardot}{\kern0pt}sgf{\isacharunderscore}{\kern0pt}gfix}\ {\isacharbraceleft}{\kern0pt}{\isadigit{1}}{\isadigit{0}}{\isacharcomma}{\kern0pt}\ {\isadigit{1}}{\isadigit{1}}{\isacharbraceright}{\kern0pt}\ \isaconst{lvnAr}{\isacharparenright}{\kern0pt}\ \isavar{bd}{\isacharparenright}{\kern0pt}\ \isabound{{\isasymDelta}}\ \isabound{{\isasymphi}}{\isasymrbrakk}\ {\isasymLongrightarrow}\ \isaconst{prf{\isacharunderscore}{\kern0pt}derives{\isachardot}{\kern0pt}entails}\ {\isacharparenleft}{\kern0pt}\isaconst{sri{\isacharunderscore}{\kern0pt}host{\isachardot}{\kern0pt}sri{\isacharunderscore}{\kern0pt}derives}\ {\isacharbraceleft}{\kern0pt}{\isadigit{1}}{\isadigit{0}}{\isacharcomma}{\kern0pt}\ {\isadigit{1}}{\isadigit{1}}{\isacharbraceright}{\kern0pt}\ \isaconst{lvnAr}\ {\isacharparenleft}{\kern0pt}\isaconst{lvnAnte}\ \isavar{KU}\ \isavar{KH}{\isacharparenright}{\kern0pt}\ {\isacharparenleft}{\kern0pt}\isaconst{sri{\isacharunderscore}{\kern0pt}tab{\isachardot}{\kern0pt}sgf{\isacharunderscore}{\kern0pt}gfix}\ {\isacharbraceleft}{\kern0pt}{\isadigit{1}}{\isadigit{0}}{\isacharcomma}{\kern0pt}\ {\isadigit{1}}{\isadigit{1}}{\isacharbraceright}{\kern0pt}\ \isaconst{lvnAr}{\isacharparenright}{\kern0pt}\ \isavar{bd}{\isacharparenright}{\kern0pt}\ \isavar{{\isasymGamma}}\ {\isacharparenleft}{\kern0pt}\isaconst{lvnT}\ \isavar{KU}\ \isavar{KH}\ \isavar{b}\ \isactrlbold {\isasymcdot}\ \isavar{j}{\isacharparenright}{\kern0pt}}%
}%
\SNIP{SIGA-Paper-Statements:thm:lvn-genuine-0}{%
\isakeywordONE{thm}\isamarkupfalse%
\ lvn{\isacharunderscore}{\kern0pt}genuine%
\isanewline%
}%
\SNIP{SIGA-Paper-Statements:thm:lvn-genuine-1}{%
\isa{{\isasymemptyset}\ {\isasymturnstile}\ \isaconst{iChkD}\ {\isacharparenleft}{\kern0pt}\isaconst{drvChkIdxG}\ {\isacharparenleft}{\kern0pt}\isaconst{lvnL}\ \isavar{a}{\isacharparenright}{\kern0pt}{\isacharparenright}{\kern0pt}\ {\isacharparenleft}{\kern0pt}\isactrlbold n\isavar{p}{\isacharparenright}{\kern0pt}\ {\isacharparenleft}{\kern0pt}\isactrlbold n{\isasymlbrace}\isavar{c}{\isasymrbrace}{\isacharparenright}{\kern0pt}\ {\isasymLongrightarrow}\ {\isasymexists}\isabound{P}{\isachardot}{\kern0pt}\ \isavar{p}\ {\isacharequal}{\kern0pt}\ {\isasymlbrace}\isabound{P}{\isasymrbrace}\ {\isasymand}\ \isaconst{prf{\isacharunderscore}{\kern0pt}derives{\isachardot}{\kern0pt}proves}\ {\isacharparenleft}{\kern0pt}\isaconst{sri{\isacharunderscore}{\kern0pt}host{\isachardot}{\kern0pt}sri{\isacharunderscore}{\kern0pt}derives}\ {\isacharbraceleft}{\kern0pt}{\isadigit{1}}{\isadigit{0}}{\isacharcomma}{\kern0pt}\ {\isadigit{1}}{\isadigit{1}}{\isacharbraceright}{\kern0pt}\ \isaconst{lvnAr}\ {\isacharparenleft}{\kern0pt}\isaconst{lvnAnte}\ \isaconst{lvnKU}\ \isaconst{lvnKH}{\isacharparenright}{\kern0pt}\ {\isacharparenleft}{\kern0pt}\isaconst{sri{\isacharunderscore}{\kern0pt}tab{\isachardot}{\kern0pt}sgf{\isacharunderscore}{\kern0pt}gfix}\ {\isacharbraceleft}{\kern0pt}{\isadigit{1}}{\isadigit{0}}{\isacharcomma}{\kern0pt}\ {\isadigit{1}}{\isadigit{1}}{\isacharbraceright}{\kern0pt}\ \isaconst{lvnAr}{\isacharparenright}{\kern0pt}\ {\isacharparenleft}{\kern0pt}\isaconst{lvnB}\ \isavar{a}{\isacharparenright}{\kern0pt}{\isacharparenright}{\kern0pt}\ \isabound{P}\ {\isasymemptyset}\ \isavar{c}}%
}%
\SNIP{SIGA-Paper-Statements:thm:lvn-IN-0}{%
\isakeywordONE{thm}\isamarkupfalse%
\ lvn{\isacharunderscore}{\kern0pt}IN%
\isanewline%
}%
\SNIP{SIGA-Paper-Statements:thm:lvn-IN-1}{%
\isa{\isaconst{lvnOK}\ \isavar{bd}\ \isavar{a}\ {\isasymLongrightarrow}\ \isaconst{c{\isadigit{3}}x{\isacharunderscore}{\kern0pt}trc{\isachardot}{\kern0pt}c{\isadigit{3}}x{\isacharunderscore}{\kern0pt}riIN}\ {\isacharbraceleft}{\kern0pt}{\isadigit{1}}{\isadigit{0}}{\isacharcomma}{\kern0pt}\ {\isadigit{1}}{\isadigit{1}}{\isacharbraceright}{\kern0pt}\ \isaconst{lvnAr}\ {\isacharparenleft}{\kern0pt}\isaconst{lvnAnte}\ \isaconst{lvnKU}\ \isaconst{lvnKH}{\isacharparenright}{\kern0pt}\ \isavar{bd}\ {\isacharparenleft}{\kern0pt}\isaconst{c{\isadigit{3}}xPhi}\ {\isacharparenleft}{\kern0pt}\isaconst{lvnS}\ \isaconst{lvnKU}\ \isaconst{lvnKH}\ {\isacharparenleft}{\kern0pt}\isactrlbold n\isavar{a}{\isacharparenright}{\kern0pt}\ {\isacharparenleft}{\kern0pt}\isactrlbold n\isavar{a}{\isacharparenright}{\kern0pt}{\isacharparenright}{\kern0pt}{\isacharparenright}{\kern0pt}\ {\isacharparenleft}{\kern0pt}\isaconst{lvnS}\ \isaconst{lvnKU}\ \isaconst{lvnKH}\ {\isacharparenleft}{\kern0pt}\isactrlbold n\isavar{a}{\isacharparenright}{\kern0pt}\ {\isacharparenleft}{\kern0pt}\isactrlbold n\isavar{a}{\isacharparenright}{\kern0pt}{\isacharparenright}{\kern0pt}}%
}%
\SNIP{SIGA-Paper-Statements:thm:lvp-CO-0}{%
\isakeywordONE{thm}\isamarkupfalse%
\ lvp{\isacharunderscore}{\kern0pt}CO%
\isanewline%
}%
\SNIP{SIGA-Paper-Statements:thm:lvp-CO-1}{%
\isa{\isaconst{lvnOK}\ \isavar{bd}\ \isavar{a}\ {\isasymLongrightarrow}\ \isaconst{c{\isadigit{3}}x{\isacharunderscore}{\kern0pt}trc{\isachardot}{\kern0pt}c{\isadigit{3}}x{\isacharunderscore}{\kern0pt}riCO}\ {\isacharbraceleft}{\kern0pt}{\isadigit{1}}{\isadigit{0}}{\isacharcomma}{\kern0pt}\ {\isadigit{1}}{\isadigit{1}}{\isacharbraceright}{\kern0pt}\ \isaconst{lvnAr}\ {\isacharparenleft}{\kern0pt}\isaconst{lvnAnte}\ \isaconst{lvnKU}\ \isaconst{lvnKH}{\isacharparenright}{\kern0pt}\ \isavar{bd}\ {\isacharparenleft}{\kern0pt}\isaconst{c{\isadigit{3}}xPhi}\ {\isacharparenleft}{\kern0pt}\isaconst{lvnS}\ \isaconst{lvnKU}\ \isaconst{lvnKH}\ {\isacharparenleft}{\kern0pt}\isactrlbold n\isavar{a}{\isacharparenright}{\kern0pt}\ {\isacharparenleft}{\kern0pt}\isactrlbold n\isavar{a}{\isacharparenright}{\kern0pt}{\isacharparenright}{\kern0pt}{\isacharparenright}{\kern0pt}\ {\isacharparenleft}{\kern0pt}\isaconst{lvnS}\ \isaconst{lvnKU}\ \isaconst{lvnKH}\ {\isacharparenleft}{\kern0pt}\isactrlbold n\isavar{a}{\isacharparenright}{\kern0pt}\ {\isacharparenleft}{\kern0pt}\isactrlbold n\isavar{a}{\isacharparenright}{\kern0pt}{\isacharparenright}{\kern0pt}}%
}%
\SNIP{SIGA-Paper-Statements:thm:lvn-step-cond-0}{%
\isakeywordONE{thm}\isamarkupfalse%
\ lvn{\isacharunderscore}{\kern0pt}step{\isacharunderscore}{\kern0pt}cond%
\isanewline%
}%
\SNIP{SIGA-Paper-Statements:thm:lvn-step-cond-1}{%
\isa{{\isasymlbrakk}\isaconst{lvnOK}\ \isavar{bd}\ {\isacharparenleft}{\kern0pt}\isaconst{Suc}\ \isavar{a}{\isacharparenright}{\kern0pt}{\isacharsemicolon}{\kern0pt}\ \isaconst{c{\isadigit{3}}x{\isacharunderscore}{\kern0pt}trc{\isachardot}{\kern0pt}c{\isadigit{3}}x{\isacharunderscore}{\kern0pt}riIN}\ {\isacharbraceleft}{\kern0pt}{\isadigit{1}}{\isadigit{0}}{\isacharcomma}{\kern0pt}\ {\isadigit{1}}{\isadigit{1}}{\isacharbraceright}{\kern0pt}\ \isaconst{lvnAr}\ {\isacharparenleft}{\kern0pt}\isaconst{lvnAnte}\ \isaconst{lvnKU}\ \isaconst{lvnKH}{\isacharparenright}{\kern0pt}\ \isavar{bd}\ {\isacharparenleft}{\kern0pt}\isaconst{c{\isadigit{3}}xPhi}\ {\isacharparenleft}{\kern0pt}\isaconst{lvnS}\ \isaconst{lvnKU}\ \isaconst{lvnKH}\ {\isacharparenleft}{\kern0pt}\isactrlbold n\isavar{a}{\isacharparenright}{\kern0pt}\ {\isacharparenleft}{\kern0pt}\isactrlbold n\isavar{a}{\isacharparenright}{\kern0pt}{\isacharparenright}{\kern0pt}{\isacharparenright}{\kern0pt}\ {\isacharparenleft}{\kern0pt}\isaconst{lvnS}\ \isaconst{lvnKU}\ \isaconst{lvnKH}\ {\isacharparenleft}{\kern0pt}\isactrlbold n\isavar{a}{\isacharparenright}{\kern0pt}\ {\isacharparenleft}{\kern0pt}\isactrlbold n\isavar{a}{\isacharparenright}{\kern0pt}{\isacharparenright}{\kern0pt}{\isacharsemicolon}{\kern0pt}\ \isaconst{c{\isadigit{3}}x{\isacharunderscore}{\kern0pt}trc{\isachardot}{\kern0pt}c{\isadigit{3}}x{\isacharunderscore}{\kern0pt}riCO}\ {\isacharbraceleft}{\kern0pt}{\isadigit{1}}{\isadigit{0}}{\isacharcomma}{\kern0pt}\ {\isadigit{1}}{\isadigit{1}}{\isacharbraceright}{\kern0pt}\ \isaconst{lvnAr}\ {\isacharparenleft}{\kern0pt}\isaconst{lvnAnte}\ \isaconst{lvnKU}\ \isaconst{lvnKH}{\isacharparenright}{\kern0pt}\ \isavar{bd}\ {\isacharparenleft}{\kern0pt}\isaconst{c{\isadigit{3}}xPhi}\ {\isacharparenleft}{\kern0pt}\isaconst{lvnS}\ \isaconst{lvnKU}\ \isaconst{lvnKH}\ {\isacharparenleft}{\kern0pt}\isactrlbold n\isavar{a}{\isacharparenright}{\kern0pt}\ {\isacharparenleft}{\kern0pt}\isactrlbold n\isavar{a}{\isacharparenright}{\kern0pt}{\isacharparenright}{\kern0pt}{\isacharparenright}{\kern0pt}\ {\isacharparenleft}{\kern0pt}\isaconst{lvnS}\ \isaconst{lvnKU}\ \isaconst{lvnKH}\ {\isacharparenleft}{\kern0pt}\isactrlbold n\isavar{a}{\isacharparenright}{\kern0pt}\ {\isacharparenleft}{\kern0pt}\isactrlbold n\isavar{a}{\isacharparenright}{\kern0pt}{\isacharparenright}{\kern0pt}{\isasymrbrakk}\ {\isasymLongrightarrow}\ \isaconst{prf{\isacharunderscore}{\kern0pt}derives{\isachardot}{\kern0pt}entails}\ {\isacharparenleft}{\kern0pt}\isaconst{sri{\isacharunderscore}{\kern0pt}host{\isachardot}{\kern0pt}sri{\isacharunderscore}{\kern0pt}derives}\ {\isacharbraceleft}{\kern0pt}{\isadigit{1}}{\isadigit{0}}{\isacharcomma}{\kern0pt}\ {\isadigit{1}}{\isadigit{1}}{\isacharbraceright}{\kern0pt}\ \isaconst{lvnAr}\ {\isacharparenleft}{\kern0pt}\isaconst{lvnAnte}\ \isaconst{lvnKU}\ \isaconst{lvnKH}{\isacharparenright}{\kern0pt}\ {\isacharparenleft}{\kern0pt}\isaconst{sri{\isacharunderscore}{\kern0pt}tab{\isachardot}{\kern0pt}sgf{\isacharunderscore}{\kern0pt}gfix}\ {\isacharbraceleft}{\kern0pt}{\isadigit{1}}{\isadigit{0}}{\isacharcomma}{\kern0pt}\ {\isadigit{1}}{\isadigit{1}}{\isacharbraceright}{\kern0pt}\ \isaconst{lvnAr}{\isacharparenright}{\kern0pt}\ \isavar{bd}{\isacharparenright}{\kern0pt}\ {\isasymemptyset}\ {\isacharparenleft}{\kern0pt}\isaconst{lvnCon}\ \isavar{a}{\isacharparenright}{\kern0pt}}%
}%
\SNIP{SIGA-Paper-Statements:thm:lvn-step-condCO-0}{%
\isakeywordONE{thm}\isamarkupfalse%
\ lvn{\isacharunderscore}{\kern0pt}step{\isacharunderscore}{\kern0pt}condCO%
\isanewline%
}%
\SNIP{SIGA-Paper-Statements:thm:lvn-step-condCO-1}{%
\isa{{\isasymlbrakk}\isaconst{lvnOK}\ \isavar{bd}\ {\isacharparenleft}{\kern0pt}\isaconst{Suc}\ \isavar{a}{\isacharparenright}{\kern0pt}{\isacharsemicolon}{\kern0pt}\ \isaconst{c{\isadigit{3}}x{\isacharunderscore}{\kern0pt}trc{\isachardot}{\kern0pt}c{\isadigit{3}}x{\isacharunderscore}{\kern0pt}riCO}\ {\isacharbraceleft}{\kern0pt}{\isadigit{1}}{\isadigit{0}}{\isacharcomma}{\kern0pt}\ {\isadigit{1}}{\isadigit{1}}{\isacharbraceright}{\kern0pt}\ \isaconst{lvnAr}\ {\isacharparenleft}{\kern0pt}\isaconst{lvnAnte}\ \isaconst{lvnKU}\ \isaconst{lvnKH}{\isacharparenright}{\kern0pt}\ \isavar{bd}\ {\isacharparenleft}{\kern0pt}\isaconst{c{\isadigit{3}}xPhi}\ {\isacharparenleft}{\kern0pt}\isaconst{lvnS}\ \isaconst{lvnKU}\ \isaconst{lvnKH}\ {\isacharparenleft}{\kern0pt}\isactrlbold n\isavar{a}{\isacharparenright}{\kern0pt}\ {\isacharparenleft}{\kern0pt}\isactrlbold n\isavar{a}{\isacharparenright}{\kern0pt}{\isacharparenright}{\kern0pt}{\isacharparenright}{\kern0pt}\ {\isacharparenleft}{\kern0pt}\isaconst{lvnS}\ \isaconst{lvnKU}\ \isaconst{lvnKH}\ {\isacharparenleft}{\kern0pt}\isactrlbold n\isavar{a}{\isacharparenright}{\kern0pt}\ {\isacharparenleft}{\kern0pt}\isactrlbold n\isavar{a}{\isacharparenright}{\kern0pt}{\isacharparenright}{\kern0pt}{\isasymrbrakk}\ {\isasymLongrightarrow}\ \isaconst{prf{\isacharunderscore}{\kern0pt}derives{\isachardot}{\kern0pt}entails}\ {\isacharparenleft}{\kern0pt}\isaconst{sri{\isacharunderscore}{\kern0pt}host{\isachardot}{\kern0pt}sri{\isacharunderscore}{\kern0pt}derives}\ {\isacharbraceleft}{\kern0pt}{\isadigit{1}}{\isadigit{0}}{\isacharcomma}{\kern0pt}\ {\isadigit{1}}{\isadigit{1}}{\isacharbraceright}{\kern0pt}\ \isaconst{lvnAr}\ {\isacharparenleft}{\kern0pt}\isaconst{lvnAnte}\ \isaconst{lvnKU}\ \isaconst{lvnKH}{\isacharparenright}{\kern0pt}\ {\isacharparenleft}{\kern0pt}\isaconst{sri{\isacharunderscore}{\kern0pt}tab{\isachardot}{\kern0pt}sgf{\isacharunderscore}{\kern0pt}gfix}\ {\isacharbraceleft}{\kern0pt}{\isadigit{1}}{\isadigit{0}}{\isacharcomma}{\kern0pt}\ {\isadigit{1}}{\isadigit{1}}{\isacharbraceright}{\kern0pt}\ \isaconst{lvnAr}{\isacharparenright}{\kern0pt}\ \isavar{bd}{\isacharparenright}{\kern0pt}\ {\isasymemptyset}\ {\isacharparenleft}{\kern0pt}\isaconst{lvnCon}\ \isavar{a}{\isacharparenright}{\kern0pt}}%
}%
\SNIP{SIGA-Paper-Statements:thm:lvw-skel-0}{%
\isakeywordONE{thm}\isamarkupfalse%
\ lvw{\isacharunderscore}{\kern0pt}skel%
\isanewline%
}%
\SNIP{SIGA-Paper-Statements:thm:lvw-skel-1}{%
\isa{{\isasymlbrakk}\isaconst{lvw{\isacharunderscore}{\kern0pt}StepP}\ \isavar{bd}{\isacharsemicolon}{\kern0pt}\ \isaconst{wfcW}\ {\isacharparenleft}{\kern0pt}\isaconst{wftx}\ {\isacharbraceleft}{\kern0pt}{\isadigit{1}}{\isadigit{0}}{\isacharcomma}{\kern0pt}\ {\isadigit{1}}{\isadigit{1}}{\isacharbraceright}{\kern0pt}{\isacharparenright}{\kern0pt}\ \isavar{{\isasymGamma}}{\isacharsemicolon}{\kern0pt}\ \isaconst{prf{\isacharunderscore}{\kern0pt}derives{\isachardot}{\kern0pt}entails}\ {\isacharparenleft}{\kern0pt}\isaconst{sri{\isacharunderscore}{\kern0pt}host{\isachardot}{\kern0pt}sri{\isacharunderscore}{\kern0pt}derives}\ {\isacharbraceleft}{\kern0pt}{\isadigit{1}}{\isadigit{0}}{\isacharcomma}{\kern0pt}\ {\isadigit{1}}{\isadigit{1}}{\isacharbraceright}{\kern0pt}\ \isaconst{lvnAr}\ {\isacharparenleft}{\kern0pt}\isaconst{lvnAnte}\ \isaconst{lvnKU}\ \isaconst{lvnKH}{\isacharparenright}{\kern0pt}\ {\isacharparenleft}{\kern0pt}\isaconst{sri{\isacharunderscore}{\kern0pt}tab{\isachardot}{\kern0pt}sgf{\isacharunderscore}{\kern0pt}gfix}\ {\isacharbraceleft}{\kern0pt}{\isadigit{1}}{\isadigit{0}}{\isacharcomma}{\kern0pt}\ {\isadigit{1}}{\isadigit{1}}{\isacharbraceright}{\kern0pt}\ \isaconst{lvnAr}{\isacharparenright}{\kern0pt}\ \isavar{bd}{\isacharparenright}{\kern0pt}\ \isavar{{\isasymGamma}}\ {\isacharparenleft}{\kern0pt}\isaconst{sri{\isacharunderscore}{\kern0pt}acc}\ \isaconst{sri{\isacharunderscore}{\kern0pt}ltR}\ \isactrlbold {\isasymcdot}\ \isavar{y}{\isacharparenright}{\kern0pt}{\isacharsemicolon}{\kern0pt}\ \isaconst{prf{\isacharunderscore}{\kern0pt}derives{\isachardot}{\kern0pt}entails}\ {\isacharparenleft}{\kern0pt}\isaconst{sri{\isacharunderscore}{\kern0pt}host{\isachardot}{\kern0pt}sri{\isacharunderscore}{\kern0pt}derives}\ {\isacharbraceleft}{\kern0pt}{\isadigit{1}}{\isadigit{0}}{\isacharcomma}{\kern0pt}\ {\isadigit{1}}{\isadigit{1}}{\isacharbraceright}{\kern0pt}\ \isaconst{lvnAr}\ {\isacharparenleft}{\kern0pt}\isaconst{lvnAnte}\ \isaconst{lvnKU}\ \isaconst{lvnKH}{\isacharparenright}{\kern0pt}\ {\isacharparenleft}{\kern0pt}\isaconst{sri{\isacharunderscore}{\kern0pt}tab{\isachardot}{\kern0pt}sgf{\isacharunderscore}{\kern0pt}gfix}\ {\isacharbraceleft}{\kern0pt}{\isadigit{1}}{\isadigit{0}}{\isacharcomma}{\kern0pt}\ {\isadigit{1}}{\isadigit{1}}{\isacharbraceright}{\kern0pt}\ \isaconst{lvnAr}{\isacharparenright}{\kern0pt}\ \isavar{bd}{\isacharparenright}{\kern0pt}\ \isavar{{\isasymGamma}}\ {\isacharparenleft}{\kern0pt}\isavar{y}\ \isactrlbold N{\isacharparenright}{\kern0pt}{\isasymrbrakk}\ {\isasymLongrightarrow}\ \isaconst{prf{\isacharunderscore}{\kern0pt}derives{\isachardot}{\kern0pt}entails}\ {\isacharparenleft}{\kern0pt}\isaconst{sri{\isacharunderscore}{\kern0pt}host{\isachardot}{\kern0pt}sri{\isacharunderscore}{\kern0pt}derives}\ {\isacharbraceleft}{\kern0pt}{\isadigit{1}}{\isadigit{0}}{\isacharcomma}{\kern0pt}\ {\isadigit{1}}{\isadigit{1}}{\isacharbraceright}{\kern0pt}\ \isaconst{lvnAr}\ {\isacharparenleft}{\kern0pt}\isaconst{lvnAnte}\ \isaconst{lvnKU}\ \isaconst{lvnKH}{\isacharparenright}{\kern0pt}\ {\isacharparenleft}{\kern0pt}\isaconst{sri{\isacharunderscore}{\kern0pt}tab{\isachardot}{\kern0pt}sgf{\isacharunderscore}{\kern0pt}gfix}\ {\isacharbraceleft}{\kern0pt}{\isadigit{1}}{\isadigit{0}}{\isacharcomma}{\kern0pt}\ {\isadigit{1}}{\isadigit{1}}{\isacharbraceright}{\kern0pt}\ \isaconst{lvnAr}{\isacharparenright}{\kern0pt}\ \isavar{bd}{\isacharparenright}{\kern0pt}\ \isavar{{\isasymGamma}}\ {\isacharparenleft}{\kern0pt}\isaconst{bsub}\ \isavar{y}\ \isaconst{lvw{\isacharunderscore}{\kern0pt}M}{\isacharparenright}{\kern0pt}}%
}%
\SNIP{SIGA-Paper-Statements:thm:lvw-S-of-skel-0}{%
\isakeywordONE{thm}\isamarkupfalse%
\ lvw{\isacharunderscore}{\kern0pt}S{\isacharunderscore}{\kern0pt}of{\isacharunderscore}{\kern0pt}skel%
\isanewline%
}%
\SNIP{SIGA-Paper-Statements:thm:lvw-S-of-skel-1}{%
\isa{{\isasymlbrakk}\isaconst{lvw{\isacharunderscore}{\kern0pt}StepP}\ \isavar{bd}{\isacharsemicolon}{\kern0pt}\ {\isasymAnd}\isabound{{\isasymDelta}}\ \isabound{w}\ \isabound{x}{\isachardot}{\kern0pt}\ {\isasymlbrakk}\isaconst{prf{\isacharunderscore}{\kern0pt}derives{\isachardot}{\kern0pt}entails}\ {\isacharparenleft}{\kern0pt}\isaconst{sri{\isacharunderscore}{\kern0pt}host{\isachardot}{\kern0pt}sri{\isacharunderscore}{\kern0pt}derives}\ {\isacharbraceleft}{\kern0pt}{\isadigit{1}}{\isadigit{0}}{\isacharcomma}{\kern0pt}\ {\isadigit{1}}{\isadigit{1}}{\isacharbraceright}{\kern0pt}\ \isaconst{lvnAr}\ {\isacharparenleft}{\kern0pt}\isaconst{lvnAnte}\ \isaconst{lvnKU}\ \isaconst{lvnKH}{\isacharparenright}{\kern0pt}\ {\isacharparenleft}{\kern0pt}\isaconst{sri{\isacharunderscore}{\kern0pt}tab{\isachardot}{\kern0pt}sgf{\isacharunderscore}{\kern0pt}gfix}\ {\isacharbraceleft}{\kern0pt}{\isadigit{1}}{\isadigit{0}}{\isacharcomma}{\kern0pt}\ {\isadigit{1}}{\isadigit{1}}{\isacharbraceright}{\kern0pt}\ \isaconst{lvnAr}{\isacharparenright}{\kern0pt}\ \isavar{bd}{\isacharparenright}{\kern0pt}\ \isabound{{\isasymDelta}}\ {\isacharparenleft}{\kern0pt}\isabound{w}\ \isactrlbold N{\isacharparenright}{\kern0pt}{\isacharsemicolon}{\kern0pt}\ \isaconst{prf{\isacharunderscore}{\kern0pt}derives{\isachardot}{\kern0pt}entails}\ {\isacharparenleft}{\kern0pt}\isaconst{sri{\isacharunderscore}{\kern0pt}host{\isachardot}{\kern0pt}sri{\isacharunderscore}{\kern0pt}derives}\ {\isacharbraceleft}{\kern0pt}{\isadigit{1}}{\isadigit{0}}{\isacharcomma}{\kern0pt}\ {\isadigit{1}}{\isadigit{1}}{\isacharbraceright}{\kern0pt}\ \isaconst{lvnAr}\ {\isacharparenleft}{\kern0pt}\isaconst{lvnAnte}\ \isaconst{lvnKU}\ \isaconst{lvnKH}{\isacharparenright}{\kern0pt}\ {\isacharparenleft}{\kern0pt}\isaconst{sri{\isacharunderscore}{\kern0pt}tab{\isachardot}{\kern0pt}sgf{\isacharunderscore}{\kern0pt}gfix}\ {\isacharbraceleft}{\kern0pt}{\isadigit{1}}{\isadigit{0}}{\isacharcomma}{\kern0pt}\ {\isadigit{1}}{\isadigit{1}}{\isacharbraceright}{\kern0pt}\ \isaconst{lvnAr}{\isacharparenright}{\kern0pt}\ \isavar{bd}{\isacharparenright}{\kern0pt}\ \isabound{{\isasymDelta}}\ {\isacharparenleft}{\kern0pt}\isabound{x}\ \isactrlbold N{\isacharparenright}{\kern0pt}{\isasymrbrakk}\ {\isasymLongrightarrow}\ {\isasymforall}\isabound{{\isasymphi}}{\isasymin}\isaconst{set}\ {\isacharparenleft}{\kern0pt}\isavar{bd}\ {\isadigit{1}}{\isadigit{0}}\ {\isacharbrackleft}{\kern0pt}\isabound{w}{\isacharcomma}{\kern0pt}\ \isabound{x}{\isacharbrackright}{\kern0pt}{\isacharparenright}{\kern0pt}{\isachardot}{\kern0pt}\ \isaconst{prf{\isacharunderscore}{\kern0pt}derives{\isachardot}{\kern0pt}entails}\ {\isacharparenleft}{\kern0pt}\isaconst{sri{\isacharunderscore}{\kern0pt}host{\isachardot}{\kern0pt}sri{\isacharunderscore}{\kern0pt}derives}\ {\isacharbraceleft}{\kern0pt}{\isadigit{1}}{\isadigit{0}}{\isacharcomma}{\kern0pt}\ {\isadigit{1}}{\isadigit{1}}{\isacharbraceright}{\kern0pt}\ \isaconst{lvnAr}\ {\isacharparenleft}{\kern0pt}\isaconst{lvnAnte}\ \isaconst{lvnKU}\ \isaconst{lvnKH}{\isacharparenright}{\kern0pt}\ {\isacharparenleft}{\kern0pt}\isaconst{sri{\isacharunderscore}{\kern0pt}tab{\isachardot}{\kern0pt}sgf{\isacharunderscore}{\kern0pt}gfix}\ {\isacharbraceleft}{\kern0pt}{\isadigit{1}}{\isadigit{0}}{\isacharcomma}{\kern0pt}\ {\isadigit{1}}{\isadigit{1}}{\isacharbraceright}{\kern0pt}\ \isaconst{lvnAr}{\isacharparenright}{\kern0pt}\ \isavar{bd}{\isacharparenright}{\kern0pt}\ \isabound{{\isasymDelta}}\ \isabound{{\isasymphi}}{\isacharsemicolon}{\kern0pt}\ \isaconst{wfcW}\ {\isacharparenleft}{\kern0pt}\isaconst{wftx}\ {\isacharbraceleft}{\kern0pt}{\isadigit{1}}{\isadigit{0}}{\isacharcomma}{\kern0pt}\ {\isadigit{1}}{\isadigit{1}}{\isacharbraceright}{\kern0pt}{\isacharparenright}{\kern0pt}\ \isavar{{\isasymGamma}}{\isasymrbrakk}\ {\isasymLongrightarrow}\ \isaconst{prf{\isacharunderscore}{\kern0pt}derives{\isachardot}{\kern0pt}entails}\ {\isacharparenleft}{\kern0pt}\isaconst{sri{\isacharunderscore}{\kern0pt}host{\isachardot}{\kern0pt}sri{\isacharunderscore}{\kern0pt}derives}\ {\isacharbraceleft}{\kern0pt}{\isadigit{1}}{\isadigit{0}}{\isacharcomma}{\kern0pt}\ {\isadigit{1}}{\isadigit{1}}{\isacharbraceright}{\kern0pt}\ \isaconst{lvnAr}\ {\isacharparenleft}{\kern0pt}\isaconst{lvnAnte}\ \isaconst{lvnKU}\ \isaconst{lvnKH}{\isacharparenright}{\kern0pt}\ {\isacharparenleft}{\kern0pt}\isaconst{sri{\isacharunderscore}{\kern0pt}tab{\isachardot}{\kern0pt}sgf{\isacharunderscore}{\kern0pt}gfix}\ {\isacharbraceleft}{\kern0pt}{\isadigit{1}}{\isadigit{0}}{\isacharcomma}{\kern0pt}\ {\isadigit{1}}{\isadigit{1}}{\isacharbraceright}{\kern0pt}\ \isaconst{lvnAr}{\isacharparenright}{\kern0pt}\ \isavar{bd}{\isacharparenright}{\kern0pt}\ \isavar{{\isasymGamma}}\ \isaconst{lvw{\isacharunderscore}{\kern0pt}SinS}\isasep\isanewline
}%
\SNIP{SIGA-Paper-Statements:thm:lvw-S-of-skel-2}{%
{\isasymlbrakk}\isaconst{lvw{\isacharunderscore}{\kern0pt}StepP}\ \isavar{bd}{\isacharsemicolon}{\kern0pt}\ {\isasymAnd}\isabound{{\isasymDelta}}\ \isabound{w}\ \isabound{x}{\isachardot}{\kern0pt}\ {\isasymlbrakk}\isaconst{prf{\isacharunderscore}{\kern0pt}derives{\isachardot}{\kern0pt}entails}\ {\isacharparenleft}{\kern0pt}\isaconst{sri{\isacharunderscore}{\kern0pt}host{\isachardot}{\kern0pt}sri{\isacharunderscore}{\kern0pt}derives}\ {\isacharbraceleft}{\kern0pt}{\isadigit{1}}{\isadigit{0}}{\isacharcomma}{\kern0pt}\ {\isadigit{1}}{\isadigit{1}}{\isacharbraceright}{\kern0pt}\ \isaconst{lvnAr}\ {\isacharparenleft}{\kern0pt}\isaconst{lvnAnte}\ \isaconst{lvnKU}\ \isaconst{lvnKH}{\isacharparenright}{\kern0pt}\ {\isacharparenleft}{\kern0pt}\isaconst{sri{\isacharunderscore}{\kern0pt}tab{\isachardot}{\kern0pt}sgf{\isacharunderscore}{\kern0pt}gfix}\ {\isacharbraceleft}{\kern0pt}{\isadigit{1}}{\isadigit{0}}{\isacharcomma}{\kern0pt}\ {\isadigit{1}}{\isadigit{1}}{\isacharbraceright}{\kern0pt}\ \isaconst{lvnAr}{\isacharparenright}{\kern0pt}\ \isavar{bd}{\isacharparenright}{\kern0pt}\ \isabound{{\isasymDelta}}\ {\isacharparenleft}{\kern0pt}\isabound{w}\ \isactrlbold N{\isacharparenright}{\kern0pt}{\isacharsemicolon}{\kern0pt}\ \isaconst{prf{\isacharunderscore}{\kern0pt}derives{\isachardot}{\kern0pt}entails}\ {\isacharparenleft}{\kern0pt}\isaconst{sri{\isacharunderscore}{\kern0pt}host{\isachardot}{\kern0pt}sri{\isacharunderscore}{\kern0pt}derives}\ {\isacharbraceleft}{\kern0pt}{\isadigit{1}}{\isadigit{0}}{\isacharcomma}{\kern0pt}\ {\isadigit{1}}{\isadigit{1}}{\isacharbraceright}{\kern0pt}\ \isaconst{lvnAr}\ {\isacharparenleft}{\kern0pt}\isaconst{lvnAnte}\ \isaconst{lvnKU}\ \isaconst{lvnKH}{\isacharparenright}{\kern0pt}\ {\isacharparenleft}{\kern0pt}\isaconst{sri{\isacharunderscore}{\kern0pt}tab{\isachardot}{\kern0pt}sgf{\isacharunderscore}{\kern0pt}gfix}\ {\isacharbraceleft}{\kern0pt}{\isadigit{1}}{\isadigit{0}}{\isacharcomma}{\kern0pt}\ {\isadigit{1}}{\isadigit{1}}{\isacharbraceright}{\kern0pt}\ \isaconst{lvnAr}{\isacharparenright}{\kern0pt}\ \isavar{bd}{\isacharparenright}{\kern0pt}\ \isabound{{\isasymDelta}}\ {\isacharparenleft}{\kern0pt}\isabound{x}\ \isactrlbold N{\isacharparenright}{\kern0pt}{\isasymrbrakk}\ {\isasymLongrightarrow}\ {\isasymforall}\isabound{{\isasymphi}}{\isasymin}\isaconst{set}\ {\isacharparenleft}{\kern0pt}\isavar{bd}\ {\isadigit{1}}{\isadigit{0}}\ {\isacharbrackleft}{\kern0pt}\isabound{w}{\isacharcomma}{\kern0pt}\ \isabound{x}{\isacharbrackright}{\kern0pt}{\isacharparenright}{\kern0pt}{\isachardot}{\kern0pt}\ \isaconst{prf{\isacharunderscore}{\kern0pt}derives{\isachardot}{\kern0pt}entails}\ {\isacharparenleft}{\kern0pt}\isaconst{sri{\isacharunderscore}{\kern0pt}host{\isachardot}{\kern0pt}sri{\isacharunderscore}{\kern0pt}derives}\ {\isacharbraceleft}{\kern0pt}{\isadigit{1}}{\isadigit{0}}{\isacharcomma}{\kern0pt}\ {\isadigit{1}}{\isadigit{1}}{\isacharbraceright}{\kern0pt}\ \isaconst{lvnAr}\ {\isacharparenleft}{\kern0pt}\isaconst{lvnAnte}\ \isaconst{lvnKU}\ \isaconst{lvnKH}{\isacharparenright}{\kern0pt}\ {\isacharparenleft}{\kern0pt}\isaconst{sri{\isacharunderscore}{\kern0pt}tab{\isachardot}{\kern0pt}sgf{\isacharunderscore}{\kern0pt}gfix}\ {\isacharbraceleft}{\kern0pt}{\isadigit{1}}{\isadigit{0}}{\isacharcomma}{\kern0pt}\ {\isadigit{1}}{\isadigit{1}}{\isacharbraceright}{\kern0pt}\ \isaconst{lvnAr}{\isacharparenright}{\kern0pt}\ \isavar{bd}{\isacharparenright}{\kern0pt}\ \isabound{{\isasymDelta}}\ \isabound{{\isasymphi}}{\isacharsemicolon}{\kern0pt}\ \isaconst{wfcW}\ {\isacharparenleft}{\kern0pt}\isaconst{wftx}\ {\isacharbraceleft}{\kern0pt}{\isadigit{1}}{\isadigit{0}}{\isacharcomma}{\kern0pt}\ {\isadigit{1}}{\isadigit{1}}{\isacharbraceright}{\kern0pt}{\isacharparenright}{\kern0pt}\ \isavar{{\isasymGamma}}{\isasymrbrakk}\ {\isasymLongrightarrow}\ \isaconst{prf{\isacharunderscore}{\kern0pt}derives{\isachardot}{\kern0pt}entails}\ {\isacharparenleft}{\kern0pt}\isaconst{sri{\isacharunderscore}{\kern0pt}host{\isachardot}{\kern0pt}sri{\isacharunderscore}{\kern0pt}derives}\ {\isacharbraceleft}{\kern0pt}{\isadigit{1}}{\isadigit{0}}{\isacharcomma}{\kern0pt}\ {\isadigit{1}}{\isadigit{1}}{\isacharbraceright}{\kern0pt}\ \isaconst{lvnAr}\ {\isacharparenleft}{\kern0pt}\isaconst{lvnAnte}\ \isaconst{lvnKU}\ \isaconst{lvnKH}{\isacharparenright}{\kern0pt}\ {\isacharparenleft}{\kern0pt}\isaconst{sri{\isacharunderscore}{\kern0pt}tab{\isachardot}{\kern0pt}sgf{\isacharunderscore}{\kern0pt}gfix}\ {\isacharbraceleft}{\kern0pt}{\isadigit{1}}{\isadigit{0}}{\isacharcomma}{\kern0pt}\ {\isadigit{1}}{\isadigit{1}}{\isacharbraceright}{\kern0pt}\ \isaconst{lvnAr}{\isacharparenright}{\kern0pt}\ \isavar{bd}{\isacharparenright}{\kern0pt}\ \isavar{{\isasymGamma}}\ \isaconst{lvw{\isacharunderscore}{\kern0pt}SoutS}}%
}%
\SNIP{SIGA-Paper-Statements:thm:lvw-S-of-skel0-0}{%
\isakeywordONE{thm}\isamarkupfalse%
\ lvw{\isacharunderscore}{\kern0pt}S{\isacharunderscore}{\kern0pt}of{\isacharunderscore}{\kern0pt}skel{\isadigit{0}}%
\isanewline%
}%
\SNIP{SIGA-Paper-Statements:thm:lvw-S-of-skel0-1}{%
\isa{{\isasymlbrakk}\isaconst{lvw{\isacharunderscore}{\kern0pt}StepP}\ {\isacharparenleft}{\kern0pt}{\isasymlambda}{\isacharunderscore}{\kern0pt}\ {\isacharunderscore}{\kern0pt}{\isachardot}{\kern0pt}\ {\isacharbrackleft}{\kern0pt}{\isacharbrackright}{\kern0pt}{\isacharparenright}{\kern0pt}{\isacharsemicolon}{\kern0pt}\ \isaconst{wfcW}\ {\isacharparenleft}{\kern0pt}\isaconst{wftx}\ {\isacharbraceleft}{\kern0pt}{\isadigit{1}}{\isadigit{0}}{\isacharcomma}{\kern0pt}\ {\isadigit{1}}{\isadigit{1}}{\isacharbraceright}{\kern0pt}{\isacharparenright}{\kern0pt}\ \isavar{{\isasymGamma}}{\isasymrbrakk}\ {\isasymLongrightarrow}\ \isaconst{prf{\isacharunderscore}{\kern0pt}derives{\isachardot}{\kern0pt}entails}\ {\isacharparenleft}{\kern0pt}\isaconst{sri{\isacharunderscore}{\kern0pt}host{\isachardot}{\kern0pt}sri{\isacharunderscore}{\kern0pt}derives}\ {\isacharbraceleft}{\kern0pt}{\isadigit{1}}{\isadigit{0}}{\isacharcomma}{\kern0pt}\ {\isadigit{1}}{\isadigit{1}}{\isacharbraceright}{\kern0pt}\ \isaconst{lvnAr}\ {\isacharparenleft}{\kern0pt}\isaconst{lvnAnte}\ \isaconst{lvnKU}\ \isaconst{lvnKH}{\isacharparenright}{\kern0pt}\ {\isacharparenleft}{\kern0pt}\isaconst{sri{\isacharunderscore}{\kern0pt}tab{\isachardot}{\kern0pt}sgf{\isacharunderscore}{\kern0pt}gfix}\ {\isacharbraceleft}{\kern0pt}{\isadigit{1}}{\isadigit{0}}{\isacharcomma}{\kern0pt}\ {\isadigit{1}}{\isadigit{1}}{\isacharbraceright}{\kern0pt}\ \isaconst{lvnAr}{\isacharparenright}{\kern0pt}\ {\isacharparenleft}{\kern0pt}{\isasymlambda}{\isacharunderscore}{\kern0pt}\ {\isacharunderscore}{\kern0pt}{\isachardot}{\kern0pt}\ {\isacharbrackleft}{\kern0pt}{\isacharbrackright}{\kern0pt}{\isacharparenright}{\kern0pt}{\isacharparenright}{\kern0pt}\ \isavar{{\isasymGamma}}\ \isaconst{lvw{\isacharunderscore}{\kern0pt}SinS}\isasep\isanewline
}%
\SNIP{SIGA-Paper-Statements:thm:lvw-S-of-skel0-2}{%
{\isasymlbrakk}\isaconst{lvw{\isacharunderscore}{\kern0pt}StepP}\ {\isacharparenleft}{\kern0pt}{\isasymlambda}{\isacharunderscore}{\kern0pt}\ {\isacharunderscore}{\kern0pt}{\isachardot}{\kern0pt}\ {\isacharbrackleft}{\kern0pt}{\isacharbrackright}{\kern0pt}{\isacharparenright}{\kern0pt}{\isacharsemicolon}{\kern0pt}\ \isaconst{wfcW}\ {\isacharparenleft}{\kern0pt}\isaconst{wftx}\ {\isacharbraceleft}{\kern0pt}{\isadigit{1}}{\isadigit{0}}{\isacharcomma}{\kern0pt}\ {\isadigit{1}}{\isadigit{1}}{\isacharbraceright}{\kern0pt}{\isacharparenright}{\kern0pt}\ \isavar{{\isasymGamma}}{\isasymrbrakk}\ {\isasymLongrightarrow}\ \isaconst{prf{\isacharunderscore}{\kern0pt}derives{\isachardot}{\kern0pt}entails}\ {\isacharparenleft}{\kern0pt}\isaconst{sri{\isacharunderscore}{\kern0pt}host{\isachardot}{\kern0pt}sri{\isacharunderscore}{\kern0pt}derives}\ {\isacharbraceleft}{\kern0pt}{\isadigit{1}}{\isadigit{0}}{\isacharcomma}{\kern0pt}\ {\isadigit{1}}{\isadigit{1}}{\isacharbraceright}{\kern0pt}\ \isaconst{lvnAr}\ {\isacharparenleft}{\kern0pt}\isaconst{lvnAnte}\ \isaconst{lvnKU}\ \isaconst{lvnKH}{\isacharparenright}{\kern0pt}\ {\isacharparenleft}{\kern0pt}\isaconst{sri{\isacharunderscore}{\kern0pt}tab{\isachardot}{\kern0pt}sgf{\isacharunderscore}{\kern0pt}gfix}\ {\isacharbraceleft}{\kern0pt}{\isadigit{1}}{\isadigit{0}}{\isacharcomma}{\kern0pt}\ {\isadigit{1}}{\isadigit{1}}{\isacharbraceright}{\kern0pt}\ \isaconst{lvnAr}{\isacharparenright}{\kern0pt}\ {\isacharparenleft}{\kern0pt}{\isasymlambda}{\isacharunderscore}{\kern0pt}\ {\isacharunderscore}{\kern0pt}{\isachardot}{\kern0pt}\ {\isacharbrackleft}{\kern0pt}{\isacharbrackright}{\kern0pt}{\isacharparenright}{\kern0pt}{\isacharparenright}{\kern0pt}\ \isavar{{\isasymGamma}}\ \isaconst{lvw{\isacharunderscore}{\kern0pt}SoutS}}%
}%
\SNIP{SIGA-Paper-Statements:thm:lvw-Step-0}{%
\isakeywordONE{thm}\isamarkupfalse%
\ lvw{\isacharunderscore}{\kern0pt}Step%
\isanewline%
}%
\SNIP{SIGA-Paper-Statements:thm:lvw-Step-1}{%
\isa{\isaconst{lvw{\isacharunderscore}{\kern0pt}StepP}\ {\isacharparenleft}{\kern0pt}{\isasymlambda}{\isacharunderscore}{\kern0pt}\ {\isacharunderscore}{\kern0pt}{\isachardot}{\kern0pt}\ {\isacharbrackleft}{\kern0pt}{\isacharbrackright}{\kern0pt}{\isacharparenright}{\kern0pt}}%
}%
\SNIP{SIGA-Paper-Statements:thm:lvw-TIN-0}{%
\isakeywordONE{thm}\isamarkupfalse%
\ lvw{\isacharunderscore}{\kern0pt}TIN%
\isanewline%
}%
\SNIP{SIGA-Paper-Statements:thm:lvw-TIN-1}{%
\isa{{\isasymlbrakk}\isaconst{wft}\ \isavar{l}{\isacharsemicolon}{\kern0pt}\ \isaconst{prf{\isacharunderscore}{\kern0pt}derives{\isachardot}{\kern0pt}entails}\ {\isacharparenleft}{\kern0pt}\isaconst{sri{\isacharunderscore}{\kern0pt}host{\isachardot}{\kern0pt}sri{\isacharunderscore}{\kern0pt}derives}\ {\isacharbraceleft}{\kern0pt}{\isadigit{1}}{\isadigit{0}}{\isacharcomma}{\kern0pt}\ {\isadigit{1}}{\isadigit{1}}{\isacharbraceright}{\kern0pt}\ \isaconst{lvnAr}\ {\isacharparenleft}{\kern0pt}\isaconst{lvnAnte}\ \isaconst{lvnKU}\ \isaconst{lvnKH}{\isacharparenright}{\kern0pt}\ {\isacharparenleft}{\kern0pt}\isaconst{sri{\isacharunderscore}{\kern0pt}tab{\isachardot}{\kern0pt}sgf{\isacharunderscore}{\kern0pt}gfix}\ {\isacharbraceleft}{\kern0pt}{\isadigit{1}}{\isadigit{0}}{\isacharcomma}{\kern0pt}\ {\isadigit{1}}{\isadigit{1}}{\isacharbraceright}{\kern0pt}\ \isaconst{lvnAr}{\isacharparenright}{\kern0pt}\ {\isacharparenleft}{\kern0pt}{\isasymlambda}{\isacharunderscore}{\kern0pt}\ {\isacharunderscore}{\kern0pt}{\isachardot}{\kern0pt}\ {\isacharbrackleft}{\kern0pt}{\isacharbrackright}{\kern0pt}{\isacharparenright}{\kern0pt}{\isacharparenright}{\kern0pt}\ \isavar{{\isasymDelta}{\isadigit{0}}{\isachardot}{\kern0pt}{\isadigit{0}}}\ {\isacharparenleft}{\kern0pt}\isavar{l}\ \isactrlbold N{\isacharparenright}{\kern0pt}{\isacharsemicolon}{\kern0pt}\ \isaconst{wfcW}\ {\isacharparenleft}{\kern0pt}\isaconst{wftx}\ {\isacharbraceleft}{\kern0pt}{\isadigit{1}}{\isadigit{0}}{\isacharcomma}{\kern0pt}\ {\isadigit{1}}{\isadigit{1}}{\isacharbraceright}{\kern0pt}{\isacharparenright}{\kern0pt}\ \isavar{{\isasymDelta}}{\isacharsemicolon}{\kern0pt}\ {\isasymAnd}\isabound{{\isasymphi}}{\isachardot}{\kern0pt}\ \isaconst{prf{\isacharunderscore}{\kern0pt}derives{\isachardot}{\kern0pt}entails}\ {\isacharparenleft}{\kern0pt}\isaconst{sri{\isacharunderscore}{\kern0pt}host{\isachardot}{\kern0pt}sri{\isacharunderscore}{\kern0pt}derives}\ {\isacharbraceleft}{\kern0pt}{\isadigit{1}}{\isadigit{0}}{\isacharcomma}{\kern0pt}\ {\isadigit{1}}{\isadigit{1}}{\isacharbraceright}{\kern0pt}\ \isaconst{lvnAr}\ {\isacharparenleft}{\kern0pt}\isaconst{lvnAnte}\ \isaconst{lvnKU}\ \isaconst{lvnKH}{\isacharparenright}{\kern0pt}\ {\isacharparenleft}{\kern0pt}\isaconst{sri{\isacharunderscore}{\kern0pt}tab{\isachardot}{\kern0pt}sgf{\isacharunderscore}{\kern0pt}gfix}\ {\isacharbraceleft}{\kern0pt}{\isadigit{1}}{\isadigit{0}}{\isacharcomma}{\kern0pt}\ {\isadigit{1}}{\isadigit{1}}{\isacharbraceright}{\kern0pt}\ \isaconst{lvnAr}{\isacharparenright}{\kern0pt}\ {\isacharparenleft}{\kern0pt}{\isasymlambda}{\isacharunderscore}{\kern0pt}\ {\isacharunderscore}{\kern0pt}{\isachardot}{\kern0pt}\ {\isacharbrackleft}{\kern0pt}{\isacharbrackright}{\kern0pt}{\isacharparenright}{\kern0pt}{\isacharparenright}{\kern0pt}\ \isavar{{\isasymDelta}{\isadigit{0}}{\isachardot}{\kern0pt}{\isadigit{0}}}\ \isabound{{\isasymphi}}\ {\isasymLongrightarrow}\ \isaconst{prf{\isacharunderscore}{\kern0pt}derives{\isachardot}{\kern0pt}entails}\ {\isacharparenleft}{\kern0pt}\isaconst{sri{\isacharunderscore}{\kern0pt}host{\isachardot}{\kern0pt}sri{\isacharunderscore}{\kern0pt}derives}\ {\isacharbraceleft}{\kern0pt}{\isadigit{1}}{\isadigit{0}}{\isacharcomma}{\kern0pt}\ {\isadigit{1}}{\isadigit{1}}{\isacharbraceright}{\kern0pt}\ \isaconst{lvnAr}\ {\isacharparenleft}{\kern0pt}\isaconst{lvnAnte}\ \isaconst{lvnKU}\ \isaconst{lvnKH}{\isacharparenright}{\kern0pt}\ {\isacharparenleft}{\kern0pt}\isaconst{sri{\isacharunderscore}{\kern0pt}tab{\isachardot}{\kern0pt}sgf{\isacharunderscore}{\kern0pt}gfix}\ {\isacharbraceleft}{\kern0pt}{\isadigit{1}}{\isadigit{0}}{\isacharcomma}{\kern0pt}\ {\isadigit{1}}{\isadigit{1}}{\isacharbraceright}{\kern0pt}\ \isaconst{lvnAr}{\isacharparenright}{\kern0pt}\ {\isacharparenleft}{\kern0pt}{\isasymlambda}{\isacharunderscore}{\kern0pt}\ {\isacharunderscore}{\kern0pt}{\isachardot}{\kern0pt}\ {\isacharbrackleft}{\kern0pt}{\isacharbrackright}{\kern0pt}{\isacharparenright}{\kern0pt}{\isacharparenright}{\kern0pt}\ \isavar{{\isasymDelta}}\ \isabound{{\isasymphi}}{\isacharsemicolon}{\kern0pt}\ {\isasymAnd}\isabound{{\isasymTheta}}\ \isabound{v}{\isachardot}{\kern0pt}\ {\isasymlbrakk}\isaconst{wfcW}\ {\isacharparenleft}{\kern0pt}\isaconst{wftx}\ {\isacharbraceleft}{\kern0pt}{\isadigit{1}}{\isadigit{0}}{\isacharcomma}{\kern0pt}\ {\isadigit{1}}{\isadigit{1}}{\isacharbraceright}{\kern0pt}{\isacharparenright}{\kern0pt}\ \isabound{{\isasymTheta}}{\isacharsemicolon}{\kern0pt}\ {\isasymAnd}\isabound{{\isasymphi}}{\isachardot}{\kern0pt}\ \isaconst{prf{\isacharunderscore}{\kern0pt}derives{\isachardot}{\kern0pt}entails}\ {\isacharparenleft}{\kern0pt}\isaconst{sri{\isacharunderscore}{\kern0pt}host{\isachardot}{\kern0pt}sri{\isacharunderscore}{\kern0pt}derives}\ {\isacharbraceleft}{\kern0pt}{\isadigit{1}}{\isadigit{0}}{\isacharcomma}{\kern0pt}\ {\isadigit{1}}{\isadigit{1}}{\isacharbraceright}{\kern0pt}\ \isaconst{lvnAr}\ {\isacharparenleft}{\kern0pt}\isaconst{lvnAnte}\ \isaconst{lvnKU}\ \isaconst{lvnKH}{\isacharparenright}{\kern0pt}\ {\isacharparenleft}{\kern0pt}\isaconst{sri{\isacharunderscore}{\kern0pt}tab{\isachardot}{\kern0pt}sgf{\isacharunderscore}{\kern0pt}gfix}\ {\isacharbraceleft}{\kern0pt}{\isadigit{1}}{\isadigit{0}}{\isacharcomma}{\kern0pt}\ {\isadigit{1}}{\isadigit{1}}{\isacharbraceright}{\kern0pt}\ \isaconst{lvnAr}{\isacharparenright}{\kern0pt}\ {\isacharparenleft}{\kern0pt}{\isasymlambda}{\isacharunderscore}{\kern0pt}\ {\isacharunderscore}{\kern0pt}{\isachardot}{\kern0pt}\ {\isacharbrackleft}{\kern0pt}{\isacharbrackright}{\kern0pt}{\isacharparenright}{\kern0pt}{\isacharparenright}{\kern0pt}\ \isavar{{\isasymDelta}{\isadigit{0}}{\isachardot}{\kern0pt}{\isadigit{0}}}\ \isabound{{\isasymphi}}\ {\isasymLongrightarrow}\ \isaconst{prf{\isacharunderscore}{\kern0pt}derives{\isachardot}{\kern0pt}entails}\ {\isacharparenleft}{\kern0pt}\isaconst{sri{\isacharunderscore}{\kern0pt}host{\isachardot}{\kern0pt}sri{\isacharunderscore}{\kern0pt}derives}\ {\isacharbraceleft}{\kern0pt}{\isadigit{1}}{\isadigit{0}}{\isacharcomma}{\kern0pt}\ {\isadigit{1}}{\isadigit{1}}{\isacharbraceright}{\kern0pt}\ \isaconst{lvnAr}\ {\isacharparenleft}{\kern0pt}\isaconst{lvnAnte}\ \isaconst{lvnKU}\ \isaconst{lvnKH}{\isacharparenright}{\kern0pt}\ {\isacharparenleft}{\kern0pt}\isaconst{sri{\isacharunderscore}{\kern0pt}tab{\isachardot}{\kern0pt}sgf{\isacharunderscore}{\kern0pt}gfix}\ {\isacharbraceleft}{\kern0pt}{\isadigit{1}}{\isadigit{0}}{\isacharcomma}{\kern0pt}\ {\isadigit{1}}{\isadigit{1}}{\isacharbraceright}{\kern0pt}\ \isaconst{lvnAr}{\isacharparenright}{\kern0pt}\ {\isacharparenleft}{\kern0pt}{\isasymlambda}{\isacharunderscore}{\kern0pt}\ {\isacharunderscore}{\kern0pt}{\isachardot}{\kern0pt}\ {\isacharbrackleft}{\kern0pt}{\isacharbrackright}{\kern0pt}{\isacharparenright}{\kern0pt}{\isacharparenright}{\kern0pt}\ \isabound{{\isasymTheta}}\ \isabound{{\isasymphi}}{\isacharsemicolon}{\kern0pt}\ \isaconst{wft}\ \isabound{v}{\isacharsemicolon}{\kern0pt}\ \isaconst{prf{\isacharunderscore}{\kern0pt}derives{\isachardot}{\kern0pt}entails}\ {\isacharparenleft}{\kern0pt}\isaconst{sri{\isacharunderscore}{\kern0pt}host{\isachardot}{\kern0pt}sri{\isacharunderscore}{\kern0pt}derives}\ {\isacharbraceleft}{\kern0pt}{\isadigit{1}}{\isadigit{0}}{\isacharcomma}{\kern0pt}\ {\isadigit{1}}{\isadigit{1}}{\isacharbraceright}{\kern0pt}\ \isaconst{lvnAr}\ {\isacharparenleft}{\kern0pt}\isaconst{lvnAnte}\ \isaconst{lvnKU}\ \isaconst{lvnKH}{\isacharparenright}{\kern0pt}\ {\isacharparenleft}{\kern0pt}\isaconst{sri{\isacharunderscore}{\kern0pt}tab{\isachardot}{\kern0pt}sgf{\isacharunderscore}{\kern0pt}gfix}\ {\isacharbraceleft}{\kern0pt}{\isadigit{1}}{\isadigit{0}}{\isacharcomma}{\kern0pt}\ {\isadigit{1}}{\isadigit{1}}{\isacharbraceright}{\kern0pt}\ \isaconst{lvnAr}{\isacharparenright}{\kern0pt}\ {\isacharparenleft}{\kern0pt}{\isasymlambda}{\isacharunderscore}{\kern0pt}\ {\isacharunderscore}{\kern0pt}{\isachardot}{\kern0pt}\ {\isacharbrackleft}{\kern0pt}{\isacharbrackright}{\kern0pt}{\isacharparenright}{\kern0pt}{\isacharparenright}{\kern0pt}\ \isabound{{\isasymTheta}}\ {\isacharparenleft}{\kern0pt}\isabound{v}\ \isactrlbold N{\isacharparenright}{\kern0pt}{\isacharsemicolon}{\kern0pt}\ \isaconst{prf{\isacharunderscore}{\kern0pt}derives{\isachardot}{\kern0pt}entails}\ {\isacharparenleft}{\kern0pt}\isaconst{sri{\isacharunderscore}{\kern0pt}host{\isachardot}{\kern0pt}sri{\isacharunderscore}{\kern0pt}derives}\ {\isacharbraceleft}{\kern0pt}{\isadigit{1}}{\isadigit{0}}{\isacharcomma}{\kern0pt}\ {\isadigit{1}}{\isadigit{1}}{\isacharbraceright}{\kern0pt}\ \isaconst{lvnAr}\ {\isacharparenleft}{\kern0pt}\isaconst{lvnAnte}\ \isaconst{lvnKU}\ \isaconst{lvnKH}{\isacharparenright}{\kern0pt}\ {\isacharparenleft}{\kern0pt}\isaconst{sri{\isacharunderscore}{\kern0pt}tab{\isachardot}{\kern0pt}sgf{\isacharunderscore}{\kern0pt}gfix}\ {\isacharbraceleft}{\kern0pt}{\isadigit{1}}{\isadigit{0}}{\isacharcomma}{\kern0pt}\ {\isadigit{1}}{\isadigit{1}}{\isacharbraceright}{\kern0pt}\ \isaconst{lvnAr}{\isacharparenright}{\kern0pt}\ {\isacharparenleft}{\kern0pt}{\isasymlambda}{\isacharunderscore}{\kern0pt}\ {\isacharunderscore}{\kern0pt}{\isachardot}{\kern0pt}\ {\isacharbrackleft}{\kern0pt}{\isacharbrackright}{\kern0pt}{\isacharparenright}{\kern0pt}{\isacharparenright}{\kern0pt}\ \isabound{{\isasymTheta}}\ {\isacharparenleft}{\kern0pt}\isaconst{sri{\isacharunderscore}{\kern0pt}ltR}\ \isactrlbold {\isasymcdot}\ \isabound{v}\ \isactrlbold {\isasymcdot}\ \isavar{l}{\isacharparenright}{\kern0pt}{\isasymrbrakk}\ {\isasymLongrightarrow}\ \isaconst{prf{\isacharunderscore}{\kern0pt}derives{\isachardot}{\kern0pt}entails}\ {\isacharparenleft}{\kern0pt}\isaconst{sri{\isacharunderscore}{\kern0pt}host{\isachardot}{\kern0pt}sri{\isacharunderscore}{\kern0pt}derives}\ {\isacharbraceleft}{\kern0pt}{\isadigit{1}}{\isadigit{0}}{\isacharcomma}{\kern0pt}\ {\isadigit{1}}{\isadigit{1}}{\isacharbraceright}{\kern0pt}\ \isaconst{lvnAr}\ {\isacharparenleft}{\kern0pt}\isaconst{lvnAnte}\ \isaconst{lvnKU}\ \isaconst{lvnKH}{\isacharparenright}{\kern0pt}\ {\isacharparenleft}{\kern0pt}\isaconst{sri{\isacharunderscore}{\kern0pt}tab{\isachardot}{\kern0pt}sgf{\isacharunderscore}{\kern0pt}gfix}\ {\isacharbraceleft}{\kern0pt}{\isadigit{1}}{\isadigit{0}}{\isacharcomma}{\kern0pt}\ {\isadigit{1}}{\isadigit{1}}{\isacharbraceright}{\kern0pt}\ \isaconst{lvnAr}{\isacharparenright}{\kern0pt}\ {\isacharparenleft}{\kern0pt}{\isasymlambda}{\isacharunderscore}{\kern0pt}\ {\isacharunderscore}{\kern0pt}{\isachardot}{\kern0pt}\ {\isacharbrackleft}{\kern0pt}{\isacharbrackright}{\kern0pt}{\isacharparenright}{\kern0pt}{\isacharparenright}{\kern0pt}\ \isabound{{\isasymTheta}}\ {\isacharparenleft}{\kern0pt}\isaconst{bsub}\ \isabound{v}\ \isaconst{lvw{\isacharunderscore}{\kern0pt}M}{\isacharparenright}{\kern0pt}{\isacharsemicolon}{\kern0pt}\ \isaconst{wft}\ \isavar{x}{\isacharsemicolon}{\kern0pt}\ \isaconst{prf{\isacharunderscore}{\kern0pt}derives{\isachardot}{\kern0pt}entails}\ {\isacharparenleft}{\kern0pt}\isaconst{sri{\isacharunderscore}{\kern0pt}host{\isachardot}{\kern0pt}sri{\isacharunderscore}{\kern0pt}derives}\ {\isacharbraceleft}{\kern0pt}{\isadigit{1}}{\isadigit{0}}{\isacharcomma}{\kern0pt}\ {\isadigit{1}}{\isadigit{1}}{\isacharbraceright}{\kern0pt}\ \isaconst{lvnAr}\ {\isacharparenleft}{\kern0pt}\isaconst{lvnAnte}\ \isaconst{lvnKU}\ \isaconst{lvnKH}{\isacharparenright}{\kern0pt}\ {\isacharparenleft}{\kern0pt}\isaconst{sri{\isacharunderscore}{\kern0pt}tab{\isachardot}{\kern0pt}sgf{\isacharunderscore}{\kern0pt}gfix}\ {\isacharbraceleft}{\kern0pt}{\isadigit{1}}{\isadigit{0}}{\isacharcomma}{\kern0pt}\ {\isadigit{1}}{\isadigit{1}}{\isacharbraceright}{\kern0pt}\ \isaconst{lvnAr}{\isacharparenright}{\kern0pt}\ {\isacharparenleft}{\kern0pt}{\isasymlambda}{\isacharunderscore}{\kern0pt}\ {\isacharunderscore}{\kern0pt}{\isachardot}{\kern0pt}\ {\isacharbrackleft}{\kern0pt}{\isacharbrackright}{\kern0pt}{\isacharparenright}{\kern0pt}{\isacharparenright}{\kern0pt}\ \isavar{{\isasymDelta}}\ {\isacharparenleft}{\kern0pt}\isavar{x}\ \isactrlbold N{\isacharparenright}{\kern0pt}{\isacharsemicolon}{\kern0pt}\ \isaconst{prf{\isacharunderscore}{\kern0pt}derives{\isachardot}{\kern0pt}entails}\ {\isacharparenleft}{\kern0pt}\isaconst{sri{\isacharunderscore}{\kern0pt}host{\isachardot}{\kern0pt}sri{\isacharunderscore}{\kern0pt}derives}\ {\isacharbraceleft}{\kern0pt}{\isadigit{1}}{\isadigit{0}}{\isacharcomma}{\kern0pt}\ {\isadigit{1}}{\isadigit{1}}{\isacharbraceright}{\kern0pt}\ \isaconst{lvnAr}\ {\isacharparenleft}{\kern0pt}\isaconst{lvnAnte}\ \isaconst{lvnKU}\ \isaconst{lvnKH}{\isacharparenright}{\kern0pt}\ {\isacharparenleft}{\kern0pt}\isaconst{sri{\isacharunderscore}{\kern0pt}tab{\isachardot}{\kern0pt}sgf{\isacharunderscore}{\kern0pt}gfix}\ {\isacharbraceleft}{\kern0pt}{\isadigit{1}}{\isadigit{0}}{\isacharcomma}{\kern0pt}\ {\isadigit{1}}{\isadigit{1}}{\isacharbraceright}{\kern0pt}\ \isaconst{lvnAr}{\isacharparenright}{\kern0pt}\ {\isacharparenleft}{\kern0pt}{\isasymlambda}{\isacharunderscore}{\kern0pt}\ {\isacharunderscore}{\kern0pt}{\isachardot}{\kern0pt}\ {\isacharbrackleft}{\kern0pt}{\isacharbrackright}{\kern0pt}{\isacharparenright}{\kern0pt}{\isacharparenright}{\kern0pt}\ \isavar{{\isasymDelta}}\ {\isacharparenleft}{\kern0pt}\isaconst{lvnTO}\ \isaconst{lvnKU}\ \isaconst{lvnKH}\ \isavar{l}\ \isactrlbold {\isasymcdot}\ \isavar{x}{\isacharparenright}{\kern0pt}{\isasymrbrakk}\ {\isasymLongrightarrow}\ \isaconst{prf{\isacharunderscore}{\kern0pt}derives{\isachardot}{\kern0pt}entails}\ {\isacharparenleft}{\kern0pt}\isaconst{sri{\isacharunderscore}{\kern0pt}host{\isachardot}{\kern0pt}sri{\isacharunderscore}{\kern0pt}derives}\ {\isacharbraceleft}{\kern0pt}{\isadigit{1}}{\isadigit{0}}{\isacharcomma}{\kern0pt}\ {\isadigit{1}}{\isadigit{1}}{\isacharbraceright}{\kern0pt}\ \isaconst{lvnAr}\ {\isacharparenleft}{\kern0pt}\isaconst{lvnAnte}\ \isaconst{lvnKU}\ \isaconst{lvnKH}{\isacharparenright}{\kern0pt}\ {\isacharparenleft}{\kern0pt}\isaconst{sri{\isacharunderscore}{\kern0pt}tab{\isachardot}{\kern0pt}sgf{\isacharunderscore}{\kern0pt}gfix}\ {\isacharbraceleft}{\kern0pt}{\isadigit{1}}{\isadigit{0}}{\isacharcomma}{\kern0pt}\ {\isadigit{1}}{\isadigit{1}}{\isacharbraceright}{\kern0pt}\ \isaconst{lvnAr}{\isacharparenright}{\kern0pt}\ {\isacharparenleft}{\kern0pt}{\isasymlambda}{\isacharunderscore}{\kern0pt}\ {\isacharunderscore}{\kern0pt}{\isachardot}{\kern0pt}\ {\isacharbrackleft}{\kern0pt}{\isacharbrackright}{\kern0pt}{\isacharparenright}{\kern0pt}{\isacharparenright}{\kern0pt}\ \isavar{{\isasymDelta}}\ {\isacharparenleft}{\kern0pt}\isaconst{lvnTO}\ \isaconst{lvnKU}\ \isaconst{lvnKH}\ \isavar{l}\ \isactrlbold {\isasymcdot}\ \isaconst{lvw{\isacharunderscore}{\kern0pt}GP}\ \isavar{l}\ \isavar{x}{\isacharparenright}{\kern0pt}}%
}%
\SNIP{SIGA-Paper-Statements:thm:lvw-TOUT-0}{%
\isakeywordONE{thm}\isamarkupfalse%
\ lvw{\isacharunderscore}{\kern0pt}TOUT%
\isanewline%
}%
\SNIP{SIGA-Paper-Statements:thm:lvw-TOUT-1}{%
\isa{{\isasymlbrakk}\isaconst{wft}\ \isavar{l}{\isacharsemicolon}{\kern0pt}\ \isaconst{prf{\isacharunderscore}{\kern0pt}derives{\isachardot}{\kern0pt}entails}\ {\isacharparenleft}{\kern0pt}\isaconst{sri{\isacharunderscore}{\kern0pt}host{\isachardot}{\kern0pt}sri{\isacharunderscore}{\kern0pt}derives}\ {\isacharbraceleft}{\kern0pt}{\isadigit{1}}{\isadigit{0}}{\isacharcomma}{\kern0pt}\ {\isadigit{1}}{\isadigit{1}}{\isacharbraceright}{\kern0pt}\ \isaconst{lvnAr}\ {\isacharparenleft}{\kern0pt}\isaconst{lvnAnte}\ \isaconst{lvnKU}\ \isaconst{lvnKH}{\isacharparenright}{\kern0pt}\ {\isacharparenleft}{\kern0pt}\isaconst{sri{\isacharunderscore}{\kern0pt}tab{\isachardot}{\kern0pt}sgf{\isacharunderscore}{\kern0pt}gfix}\ {\isacharbraceleft}{\kern0pt}{\isadigit{1}}{\isadigit{0}}{\isacharcomma}{\kern0pt}\ {\isadigit{1}}{\isadigit{1}}{\isacharbraceright}{\kern0pt}\ \isaconst{lvnAr}{\isacharparenright}{\kern0pt}\ {\isacharparenleft}{\kern0pt}{\isasymlambda}{\isacharunderscore}{\kern0pt}\ {\isacharunderscore}{\kern0pt}{\isachardot}{\kern0pt}\ {\isacharbrackleft}{\kern0pt}{\isacharbrackright}{\kern0pt}{\isacharparenright}{\kern0pt}{\isacharparenright}{\kern0pt}\ \isavar{{\isasymDelta}{\isadigit{0}}{\isachardot}{\kern0pt}{\isadigit{0}}}\ {\isacharparenleft}{\kern0pt}\isavar{l}\ \isactrlbold N{\isacharparenright}{\kern0pt}{\isacharsemicolon}{\kern0pt}\ \isaconst{wfcW}\ {\isacharparenleft}{\kern0pt}\isaconst{wftx}\ {\isacharbraceleft}{\kern0pt}{\isadigit{1}}{\isadigit{0}}{\isacharcomma}{\kern0pt}\ {\isadigit{1}}{\isadigit{1}}{\isacharbraceright}{\kern0pt}{\isacharparenright}{\kern0pt}\ \isavar{{\isasymDelta}}{\isacharsemicolon}{\kern0pt}\ {\isasymAnd}\isabound{{\isasymphi}}{\isachardot}{\kern0pt}\ \isaconst{prf{\isacharunderscore}{\kern0pt}derives{\isachardot}{\kern0pt}entails}\ {\isacharparenleft}{\kern0pt}\isaconst{sri{\isacharunderscore}{\kern0pt}host{\isachardot}{\kern0pt}sri{\isacharunderscore}{\kern0pt}derives}\ {\isacharbraceleft}{\kern0pt}{\isadigit{1}}{\isadigit{0}}{\isacharcomma}{\kern0pt}\ {\isadigit{1}}{\isadigit{1}}{\isacharbraceright}{\kern0pt}\ \isaconst{lvnAr}\ {\isacharparenleft}{\kern0pt}\isaconst{lvnAnte}\ \isaconst{lvnKU}\ \isaconst{lvnKH}{\isacharparenright}{\kern0pt}\ {\isacharparenleft}{\kern0pt}\isaconst{sri{\isacharunderscore}{\kern0pt}tab{\isachardot}{\kern0pt}sgf{\isacharunderscore}{\kern0pt}gfix}\ {\isacharbraceleft}{\kern0pt}{\isadigit{1}}{\isadigit{0}}{\isacharcomma}{\kern0pt}\ {\isadigit{1}}{\isadigit{1}}{\isacharbraceright}{\kern0pt}\ \isaconst{lvnAr}{\isacharparenright}{\kern0pt}\ {\isacharparenleft}{\kern0pt}{\isasymlambda}{\isacharunderscore}{\kern0pt}\ {\isacharunderscore}{\kern0pt}{\isachardot}{\kern0pt}\ {\isacharbrackleft}{\kern0pt}{\isacharbrackright}{\kern0pt}{\isacharparenright}{\kern0pt}{\isacharparenright}{\kern0pt}\ \isavar{{\isasymDelta}{\isadigit{0}}{\isachardot}{\kern0pt}{\isadigit{0}}}\ \isabound{{\isasymphi}}\ {\isasymLongrightarrow}\ \isaconst{prf{\isacharunderscore}{\kern0pt}derives{\isachardot}{\kern0pt}entails}\ {\isacharparenleft}{\kern0pt}\isaconst{sri{\isacharunderscore}{\kern0pt}host{\isachardot}{\kern0pt}sri{\isacharunderscore}{\kern0pt}derives}\ {\isacharbraceleft}{\kern0pt}{\isadigit{1}}{\isadigit{0}}{\isacharcomma}{\kern0pt}\ {\isadigit{1}}{\isadigit{1}}{\isacharbraceright}{\kern0pt}\ \isaconst{lvnAr}\ {\isacharparenleft}{\kern0pt}\isaconst{lvnAnte}\ \isaconst{lvnKU}\ \isaconst{lvnKH}{\isacharparenright}{\kern0pt}\ {\isacharparenleft}{\kern0pt}\isaconst{sri{\isacharunderscore}{\kern0pt}tab{\isachardot}{\kern0pt}sgf{\isacharunderscore}{\kern0pt}gfix}\ {\isacharbraceleft}{\kern0pt}{\isadigit{1}}{\isadigit{0}}{\isacharcomma}{\kern0pt}\ {\isadigit{1}}{\isadigit{1}}{\isacharbraceright}{\kern0pt}\ \isaconst{lvnAr}{\isacharparenright}{\kern0pt}\ {\isacharparenleft}{\kern0pt}{\isasymlambda}{\isacharunderscore}{\kern0pt}\ {\isacharunderscore}{\kern0pt}{\isachardot}{\kern0pt}\ {\isacharbrackleft}{\kern0pt}{\isacharbrackright}{\kern0pt}{\isacharparenright}{\kern0pt}{\isacharparenright}{\kern0pt}\ \isavar{{\isasymDelta}}\ \isabound{{\isasymphi}}{\isacharsemicolon}{\kern0pt}\ {\isasymAnd}\isabound{{\isasymTheta}}\ \isabound{v}{\isachardot}{\kern0pt}\ {\isasymlbrakk}\isaconst{wfcW}\ {\isacharparenleft}{\kern0pt}\isaconst{wftx}\ {\isacharbraceleft}{\kern0pt}{\isadigit{1}}{\isadigit{0}}{\isacharcomma}{\kern0pt}\ {\isadigit{1}}{\isadigit{1}}{\isacharbraceright}{\kern0pt}{\isacharparenright}{\kern0pt}\ \isabound{{\isasymTheta}}{\isacharsemicolon}{\kern0pt}\ {\isasymAnd}\isabound{{\isasymphi}}{\isachardot}{\kern0pt}\ \isaconst{prf{\isacharunderscore}{\kern0pt}derives{\isachardot}{\kern0pt}entails}\ {\isacharparenleft}{\kern0pt}\isaconst{sri{\isacharunderscore}{\kern0pt}host{\isachardot}{\kern0pt}sri{\isacharunderscore}{\kern0pt}derives}\ {\isacharbraceleft}{\kern0pt}{\isadigit{1}}{\isadigit{0}}{\isacharcomma}{\kern0pt}\ {\isadigit{1}}{\isadigit{1}}{\isacharbraceright}{\kern0pt}\ \isaconst{lvnAr}\ {\isacharparenleft}{\kern0pt}\isaconst{lvnAnte}\ \isaconst{lvnKU}\ \isaconst{lvnKH}{\isacharparenright}{\kern0pt}\ {\isacharparenleft}{\kern0pt}\isaconst{sri{\isacharunderscore}{\kern0pt}tab{\isachardot}{\kern0pt}sgf{\isacharunderscore}{\kern0pt}gfix}\ {\isacharbraceleft}{\kern0pt}{\isadigit{1}}{\isadigit{0}}{\isacharcomma}{\kern0pt}\ {\isadigit{1}}{\isadigit{1}}{\isacharbraceright}{\kern0pt}\ \isaconst{lvnAr}{\isacharparenright}{\kern0pt}\ {\isacharparenleft}{\kern0pt}{\isasymlambda}{\isacharunderscore}{\kern0pt}\ {\isacharunderscore}{\kern0pt}{\isachardot}{\kern0pt}\ {\isacharbrackleft}{\kern0pt}{\isacharbrackright}{\kern0pt}{\isacharparenright}{\kern0pt}{\isacharparenright}{\kern0pt}\ \isavar{{\isasymDelta}{\isadigit{0}}{\isachardot}{\kern0pt}{\isadigit{0}}}\ \isabound{{\isasymphi}}\ {\isasymLongrightarrow}\ \isaconst{prf{\isacharunderscore}{\kern0pt}derives{\isachardot}{\kern0pt}entails}\ {\isacharparenleft}{\kern0pt}\isaconst{sri{\isacharunderscore}{\kern0pt}host{\isachardot}{\kern0pt}sri{\isacharunderscore}{\kern0pt}derives}\ {\isacharbraceleft}{\kern0pt}{\isadigit{1}}{\isadigit{0}}{\isacharcomma}{\kern0pt}\ {\isadigit{1}}{\isadigit{1}}{\isacharbraceright}{\kern0pt}\ \isaconst{lvnAr}\ {\isacharparenleft}{\kern0pt}\isaconst{lvnAnte}\ \isaconst{lvnKU}\ \isaconst{lvnKH}{\isacharparenright}{\kern0pt}\ {\isacharparenleft}{\kern0pt}\isaconst{sri{\isacharunderscore}{\kern0pt}tab{\isachardot}{\kern0pt}sgf{\isacharunderscore}{\kern0pt}gfix}\ {\isacharbraceleft}{\kern0pt}{\isadigit{1}}{\isadigit{0}}{\isacharcomma}{\kern0pt}\ {\isadigit{1}}{\isadigit{1}}{\isacharbraceright}{\kern0pt}\ \isaconst{lvnAr}{\isacharparenright}{\kern0pt}\ {\isacharparenleft}{\kern0pt}{\isasymlambda}{\isacharunderscore}{\kern0pt}\ {\isacharunderscore}{\kern0pt}{\isachardot}{\kern0pt}\ {\isacharbrackleft}{\kern0pt}{\isacharbrackright}{\kern0pt}{\isacharparenright}{\kern0pt}{\isacharparenright}{\kern0pt}\ \isabound{{\isasymTheta}}\ \isabound{{\isasymphi}}{\isacharsemicolon}{\kern0pt}\ \isaconst{wft}\ \isabound{v}{\isacharsemicolon}{\kern0pt}\ \isaconst{prf{\isacharunderscore}{\kern0pt}derives{\isachardot}{\kern0pt}entails}\ {\isacharparenleft}{\kern0pt}\isaconst{sri{\isacharunderscore}{\kern0pt}host{\isachardot}{\kern0pt}sri{\isacharunderscore}{\kern0pt}derives}\ {\isacharbraceleft}{\kern0pt}{\isadigit{1}}{\isadigit{0}}{\isacharcomma}{\kern0pt}\ {\isadigit{1}}{\isadigit{1}}{\isacharbraceright}{\kern0pt}\ \isaconst{lvnAr}\ {\isacharparenleft}{\kern0pt}\isaconst{lvnAnte}\ \isaconst{lvnKU}\ \isaconst{lvnKH}{\isacharparenright}{\kern0pt}\ {\isacharparenleft}{\kern0pt}\isaconst{sri{\isacharunderscore}{\kern0pt}tab{\isachardot}{\kern0pt}sgf{\isacharunderscore}{\kern0pt}gfix}\ {\isacharbraceleft}{\kern0pt}{\isadigit{1}}{\isadigit{0}}{\isacharcomma}{\kern0pt}\ {\isadigit{1}}{\isadigit{1}}{\isacharbraceright}{\kern0pt}\ \isaconst{lvnAr}{\isacharparenright}{\kern0pt}\ {\isacharparenleft}{\kern0pt}{\isasymlambda}{\isacharunderscore}{\kern0pt}\ {\isacharunderscore}{\kern0pt}{\isachardot}{\kern0pt}\ {\isacharbrackleft}{\kern0pt}{\isacharbrackright}{\kern0pt}{\isacharparenright}{\kern0pt}{\isacharparenright}{\kern0pt}\ \isabound{{\isasymTheta}}\ {\isacharparenleft}{\kern0pt}\isabound{v}\ \isactrlbold N{\isacharparenright}{\kern0pt}{\isacharsemicolon}{\kern0pt}\ \isaconst{prf{\isacharunderscore}{\kern0pt}derives{\isachardot}{\kern0pt}entails}\ {\isacharparenleft}{\kern0pt}\isaconst{sri{\isacharunderscore}{\kern0pt}host{\isachardot}{\kern0pt}sri{\isacharunderscore}{\kern0pt}derives}\ {\isacharbraceleft}{\kern0pt}{\isadigit{1}}{\isadigit{0}}{\isacharcomma}{\kern0pt}\ {\isadigit{1}}{\isadigit{1}}{\isacharbraceright}{\kern0pt}\ \isaconst{lvnAr}\ {\isacharparenleft}{\kern0pt}\isaconst{lvnAnte}\ \isaconst{lvnKU}\ \isaconst{lvnKH}{\isacharparenright}{\kern0pt}\ {\isacharparenleft}{\kern0pt}\isaconst{sri{\isacharunderscore}{\kern0pt}tab{\isachardot}{\kern0pt}sgf{\isacharunderscore}{\kern0pt}gfix}\ {\isacharbraceleft}{\kern0pt}{\isadigit{1}}{\isadigit{0}}{\isacharcomma}{\kern0pt}\ {\isadigit{1}}{\isadigit{1}}{\isacharbraceright}{\kern0pt}\ \isaconst{lvnAr}{\isacharparenright}{\kern0pt}\ {\isacharparenleft}{\kern0pt}{\isasymlambda}{\isacharunderscore}{\kern0pt}\ {\isacharunderscore}{\kern0pt}{\isachardot}{\kern0pt}\ {\isacharbrackleft}{\kern0pt}{\isacharbrackright}{\kern0pt}{\isacharparenright}{\kern0pt}{\isacharparenright}{\kern0pt}\ \isabound{{\isasymTheta}}\ {\isacharparenleft}{\kern0pt}\isaconst{sri{\isacharunderscore}{\kern0pt}ltR}\ \isactrlbold {\isasymcdot}\ \isabound{v}\ \isactrlbold {\isasymcdot}\ \isavar{l}{\isacharparenright}{\kern0pt}{\isasymrbrakk}\ {\isasymLongrightarrow}\ \isaconst{prf{\isacharunderscore}{\kern0pt}derives{\isachardot}{\kern0pt}entails}\ {\isacharparenleft}{\kern0pt}\isaconst{sri{\isacharunderscore}{\kern0pt}host{\isachardot}{\kern0pt}sri{\isacharunderscore}{\kern0pt}derives}\ {\isacharbraceleft}{\kern0pt}{\isadigit{1}}{\isadigit{0}}{\isacharcomma}{\kern0pt}\ {\isadigit{1}}{\isadigit{1}}{\isacharbraceright}{\kern0pt}\ \isaconst{lvnAr}\ {\isacharparenleft}{\kern0pt}\isaconst{lvnAnte}\ \isaconst{lvnKU}\ \isaconst{lvnKH}{\isacharparenright}{\kern0pt}\ {\isacharparenleft}{\kern0pt}\isaconst{sri{\isacharunderscore}{\kern0pt}tab{\isachardot}{\kern0pt}sgf{\isacharunderscore}{\kern0pt}gfix}\ {\isacharbraceleft}{\kern0pt}{\isadigit{1}}{\isadigit{0}}{\isacharcomma}{\kern0pt}\ {\isadigit{1}}{\isadigit{1}}{\isacharbraceright}{\kern0pt}\ \isaconst{lvnAr}{\isacharparenright}{\kern0pt}\ {\isacharparenleft}{\kern0pt}{\isasymlambda}{\isacharunderscore}{\kern0pt}\ {\isacharunderscore}{\kern0pt}{\isachardot}{\kern0pt}\ {\isacharbrackleft}{\kern0pt}{\isacharbrackright}{\kern0pt}{\isacharparenright}{\kern0pt}{\isacharparenright}{\kern0pt}\ \isabound{{\isasymTheta}}\ {\isacharparenleft}{\kern0pt}\isaconst{bsub}\ \isabound{v}\ \isaconst{lvw{\isacharunderscore}{\kern0pt}M}{\isacharparenright}{\kern0pt}{\isacharsemicolon}{\kern0pt}\ \isaconst{wft}\ \isavar{x}{\isacharsemicolon}{\kern0pt}\ \isaconst{prf{\isacharunderscore}{\kern0pt}derives{\isachardot}{\kern0pt}entails}\ {\isacharparenleft}{\kern0pt}\isaconst{sri{\isacharunderscore}{\kern0pt}host{\isachardot}{\kern0pt}sri{\isacharunderscore}{\kern0pt}derives}\ {\isacharbraceleft}{\kern0pt}{\isadigit{1}}{\isadigit{0}}{\isacharcomma}{\kern0pt}\ {\isadigit{1}}{\isadigit{1}}{\isacharbraceright}{\kern0pt}\ \isaconst{lvnAr}\ {\isacharparenleft}{\kern0pt}\isaconst{lvnAnte}\ \isaconst{lvnKU}\ \isaconst{lvnKH}{\isacharparenright}{\kern0pt}\ {\isacharparenleft}{\kern0pt}\isaconst{sri{\isacharunderscore}{\kern0pt}tab{\isachardot}{\kern0pt}sgf{\isacharunderscore}{\kern0pt}gfix}\ {\isacharbraceleft}{\kern0pt}{\isadigit{1}}{\isadigit{0}}{\isacharcomma}{\kern0pt}\ {\isadigit{1}}{\isadigit{1}}{\isacharbraceright}{\kern0pt}\ \isaconst{lvnAr}{\isacharparenright}{\kern0pt}\ {\isacharparenleft}{\kern0pt}{\isasymlambda}{\isacharunderscore}{\kern0pt}\ {\isacharunderscore}{\kern0pt}{\isachardot}{\kern0pt}\ {\isacharbrackleft}{\kern0pt}{\isacharbrackright}{\kern0pt}{\isacharparenright}{\kern0pt}{\isacharparenright}{\kern0pt}\ \isavar{{\isasymDelta}}\ {\isacharparenleft}{\kern0pt}\isavar{x}\ \isactrlbold N{\isacharparenright}{\kern0pt}{\isacharsemicolon}{\kern0pt}\ \isaconst{prf{\isacharunderscore}{\kern0pt}derives{\isachardot}{\kern0pt}entails}\ {\isacharparenleft}{\kern0pt}\isaconst{sri{\isacharunderscore}{\kern0pt}host{\isachardot}{\kern0pt}sri{\isacharunderscore}{\kern0pt}derives}\ {\isacharbraceleft}{\kern0pt}{\isadigit{1}}{\isadigit{0}}{\isacharcomma}{\kern0pt}\ {\isadigit{1}}{\isadigit{1}}{\isacharbraceright}{\kern0pt}\ \isaconst{lvnAr}\ {\isacharparenleft}{\kern0pt}\isaconst{lvnAnte}\ \isaconst{lvnKU}\ \isaconst{lvnKH}{\isacharparenright}{\kern0pt}\ {\isacharparenleft}{\kern0pt}\isaconst{sri{\isacharunderscore}{\kern0pt}tab{\isachardot}{\kern0pt}sgf{\isacharunderscore}{\kern0pt}gfix}\ {\isacharbraceleft}{\kern0pt}{\isadigit{1}}{\isadigit{0}}{\isacharcomma}{\kern0pt}\ {\isadigit{1}}{\isadigit{1}}{\isacharbraceright}{\kern0pt}\ \isaconst{lvnAr}{\isacharparenright}{\kern0pt}\ {\isacharparenleft}{\kern0pt}{\isasymlambda}{\isacharunderscore}{\kern0pt}\ {\isacharunderscore}{\kern0pt}{\isachardot}{\kern0pt}\ {\isacharbrackleft}{\kern0pt}{\isacharbrackright}{\kern0pt}{\isacharparenright}{\kern0pt}{\isacharparenright}{\kern0pt}\ \isavar{{\isasymDelta}}\ {\isacharparenleft}{\kern0pt}\isaconst{lvnTO}\ \isaconst{lvnKU}\ \isaconst{lvnKH}\ \isavar{l}\ \isactrlbold {\isasymcdot}\ \isaconst{lvw{\isacharunderscore}{\kern0pt}GP}\ \isavar{l}\ \isavar{x}{\isacharparenright}{\kern0pt}{\isasymrbrakk}\ {\isasymLongrightarrow}\ \isaconst{prf{\isacharunderscore}{\kern0pt}derives{\isachardot}{\kern0pt}entails}\ {\isacharparenleft}{\kern0pt}\isaconst{sri{\isacharunderscore}{\kern0pt}host{\isachardot}{\kern0pt}sri{\isacharunderscore}{\kern0pt}derives}\ {\isacharbraceleft}{\kern0pt}{\isadigit{1}}{\isadigit{0}}{\isacharcomma}{\kern0pt}\ {\isadigit{1}}{\isadigit{1}}{\isacharbraceright}{\kern0pt}\ \isaconst{lvnAr}\ {\isacharparenleft}{\kern0pt}\isaconst{lvnAnte}\ \isaconst{lvnKU}\ \isaconst{lvnKH}{\isacharparenright}{\kern0pt}\ {\isacharparenleft}{\kern0pt}\isaconst{sri{\isacharunderscore}{\kern0pt}tab{\isachardot}{\kern0pt}sgf{\isacharunderscore}{\kern0pt}gfix}\ {\isacharbraceleft}{\kern0pt}{\isadigit{1}}{\isadigit{0}}{\isacharcomma}{\kern0pt}\ {\isadigit{1}}{\isadigit{1}}{\isacharbraceright}{\kern0pt}\ \isaconst{lvnAr}{\isacharparenright}{\kern0pt}\ {\isacharparenleft}{\kern0pt}{\isasymlambda}{\isacharunderscore}{\kern0pt}\ {\isacharunderscore}{\kern0pt}{\isachardot}{\kern0pt}\ {\isacharbrackleft}{\kern0pt}{\isacharbrackright}{\kern0pt}{\isacharparenright}{\kern0pt}{\isacharparenright}{\kern0pt}\ \isavar{{\isasymDelta}}\ {\isacharparenleft}{\kern0pt}\isaconst{lvnTO}\ \isaconst{lvnKU}\ \isaconst{lvnKH}\ \isavar{l}\ \isactrlbold {\isasymcdot}\ \isavar{x}{\isacharparenright}{\kern0pt}}%
}%
\SNIP{SIGA-Paper-Statements:thm:lvw-TIN-lv-0}{%
\isakeywordONE{thm}\isamarkupfalse%
\ lvw{\isacharunderscore}{\kern0pt}TIN{\isacharunderscore}{\kern0pt}lv%
\isanewline%
}%
\SNIP{SIGA-Paper-Statements:thm:lvw-TIN-lv-1}{%
\isa{{\isasymlbrakk}\isaconst{wfcW}\ {\isacharparenleft}{\kern0pt}\isaconst{wftx}\ {\isacharbraceleft}{\kern0pt}{\isadigit{1}}{\isadigit{0}}{\isacharcomma}{\kern0pt}\ {\isadigit{1}}{\isadigit{1}}{\isacharbraceright}{\kern0pt}{\isacharparenright}{\kern0pt}\ \isavar{{\isasymGamma}}{\isacharsemicolon}{\kern0pt}\ \isaconst{wft}\ \isavar{w}{\isacharsemicolon}{\kern0pt}\ \isaconst{prf{\isacharunderscore}{\kern0pt}derives{\isachardot}{\kern0pt}entails}\ {\isacharparenleft}{\kern0pt}\isaconst{sri{\isacharunderscore}{\kern0pt}host{\isachardot}{\kern0pt}sri{\isacharunderscore}{\kern0pt}derives}\ {\isacharbraceleft}{\kern0pt}{\isadigit{1}}{\isadigit{0}}{\isacharcomma}{\kern0pt}\ {\isadigit{1}}{\isadigit{1}}{\isacharbraceright}{\kern0pt}\ \isaconst{lvnAr}\ {\isacharparenleft}{\kern0pt}\isaconst{lvnAnte}\ \isaconst{lvnKU}\ \isaconst{lvnKH}{\isacharparenright}{\kern0pt}\ {\isacharparenleft}{\kern0pt}\isaconst{sri{\isacharunderscore}{\kern0pt}tab{\isachardot}{\kern0pt}sgf{\isacharunderscore}{\kern0pt}gfix}\ {\isacharbraceleft}{\kern0pt}{\isadigit{1}}{\isadigit{0}}{\isacharcomma}{\kern0pt}\ {\isadigit{1}}{\isadigit{1}}{\isacharbraceright}{\kern0pt}\ \isaconst{lvnAr}{\isacharparenright}{\kern0pt}\ {\isacharparenleft}{\kern0pt}{\isasymlambda}{\isacharunderscore}{\kern0pt}\ {\isacharunderscore}{\kern0pt}{\isachardot}{\kern0pt}\ {\isacharbrackleft}{\kern0pt}{\isacharbrackright}{\kern0pt}{\isacharparenright}{\kern0pt}{\isacharparenright}{\kern0pt}\ \isavar{{\isasymGamma}}\ {\isacharparenleft}{\kern0pt}\isavar{w}\ \isactrlbold N{\isacharparenright}{\kern0pt}{\isacharsemicolon}{\kern0pt}\ \isaconst{prf{\isacharunderscore}{\kern0pt}derives{\isachardot}{\kern0pt}entails}\ {\isacharparenleft}{\kern0pt}\isaconst{sri{\isacharunderscore}{\kern0pt}host{\isachardot}{\kern0pt}sri{\isacharunderscore}{\kern0pt}derives}\ {\isacharbraceleft}{\kern0pt}{\isadigit{1}}{\isadigit{0}}{\isacharcomma}{\kern0pt}\ {\isadigit{1}}{\isadigit{1}}{\isacharbraceright}{\kern0pt}\ \isaconst{lvnAr}\ {\isacharparenleft}{\kern0pt}\isaconst{lvnAnte}\ \isaconst{lvnKU}\ \isaconst{lvnKH}{\isacharparenright}{\kern0pt}\ {\isacharparenleft}{\kern0pt}\isaconst{sri{\isacharunderscore}{\kern0pt}tab{\isachardot}{\kern0pt}sgf{\isacharunderscore}{\kern0pt}gfix}\ {\isacharbraceleft}{\kern0pt}{\isadigit{1}}{\isadigit{0}}{\isacharcomma}{\kern0pt}\ {\isadigit{1}}{\isadigit{1}}{\isacharbraceright}{\kern0pt}\ \isaconst{lvnAr}{\isacharparenright}{\kern0pt}\ {\isacharparenleft}{\kern0pt}{\isasymlambda}{\isacharunderscore}{\kern0pt}\ {\isacharunderscore}{\kern0pt}{\isachardot}{\kern0pt}\ {\isacharbrackleft}{\kern0pt}{\isacharbrackright}{\kern0pt}{\isacharparenright}{\kern0pt}{\isacharparenright}{\kern0pt}\ \isavar{{\isasymGamma}}\ {\isacharparenleft}{\kern0pt}\isavar{x}\ \isactrlbold N{\isacharparenright}{\kern0pt}{\isacharsemicolon}{\kern0pt}\ \isaconst{prf{\isacharunderscore}{\kern0pt}derives{\isachardot}{\kern0pt}entails}\ {\isacharparenleft}{\kern0pt}\isaconst{sri{\isacharunderscore}{\kern0pt}host{\isachardot}{\kern0pt}sri{\isacharunderscore}{\kern0pt}derives}\ {\isacharbraceleft}{\kern0pt}{\isadigit{1}}{\isadigit{0}}{\isacharcomma}{\kern0pt}\ {\isadigit{1}}{\isadigit{1}}{\isacharbraceright}{\kern0pt}\ \isaconst{lvnAr}\ {\isacharparenleft}{\kern0pt}\isaconst{lvnAnte}\ \isaconst{lvnKU}\ \isaconst{lvnKH}{\isacharparenright}{\kern0pt}\ {\isacharparenleft}{\kern0pt}\isaconst{sri{\isacharunderscore}{\kern0pt}tab{\isachardot}{\kern0pt}sgf{\isacharunderscore}{\kern0pt}gfix}\ {\isacharbraceleft}{\kern0pt}{\isadigit{1}}{\isadigit{0}}{\isacharcomma}{\kern0pt}\ {\isadigit{1}}{\isadigit{1}}{\isacharbraceright}{\kern0pt}\ \isaconst{lvnAr}{\isacharparenright}{\kern0pt}\ {\isacharparenleft}{\kern0pt}{\isasymlambda}{\isacharunderscore}{\kern0pt}\ {\isacharunderscore}{\kern0pt}{\isachardot}{\kern0pt}\ {\isacharbrackleft}{\kern0pt}{\isacharbrackright}{\kern0pt}{\isacharparenright}{\kern0pt}{\isacharparenright}{\kern0pt}\ \isavar{{\isasymGamma}}\ {\isacharparenleft}{\kern0pt}\isaconst{lvnTO}\ \isaconst{lvnKU}\ \isaconst{lvnKH}\ \isavar{w}\ \isactrlbold {\isasymcdot}\ \isavar{x}{\isacharparenright}{\kern0pt}{\isasymrbrakk}\ {\isasymLongrightarrow}\ \isaconst{prf{\isacharunderscore}{\kern0pt}derives{\isachardot}{\kern0pt}entails}\ {\isacharparenleft}{\kern0pt}\isaconst{sri{\isacharunderscore}{\kern0pt}host{\isachardot}{\kern0pt}sri{\isacharunderscore}{\kern0pt}derives}\ {\isacharbraceleft}{\kern0pt}{\isadigit{1}}{\isadigit{0}}{\isacharcomma}{\kern0pt}\ {\isadigit{1}}{\isadigit{1}}{\isacharbraceright}{\kern0pt}\ \isaconst{lvnAr}\ {\isacharparenleft}{\kern0pt}\isaconst{lvnAnte}\ \isaconst{lvnKU}\ \isaconst{lvnKH}{\isacharparenright}{\kern0pt}\ {\isacharparenleft}{\kern0pt}\isaconst{sri{\isacharunderscore}{\kern0pt}tab{\isachardot}{\kern0pt}sgf{\isacharunderscore}{\kern0pt}gfix}\ {\isacharbraceleft}{\kern0pt}{\isadigit{1}}{\isadigit{0}}{\isacharcomma}{\kern0pt}\ {\isadigit{1}}{\isadigit{1}}{\isacharbraceright}{\kern0pt}\ \isaconst{lvnAr}{\isacharparenright}{\kern0pt}\ {\isacharparenleft}{\kern0pt}{\isasymlambda}{\isacharunderscore}{\kern0pt}\ {\isacharunderscore}{\kern0pt}{\isachardot}{\kern0pt}\ {\isacharbrackleft}{\kern0pt}{\isacharbrackright}{\kern0pt}{\isacharparenright}{\kern0pt}{\isacharparenright}{\kern0pt}\ \isavar{{\isasymGamma}}\ {\isacharparenleft}{\kern0pt}\isaconst{lvnTO}\ \isaconst{lvnKU}\ \isaconst{lvnKH}\ \isavar{w}\ \isactrlbold {\isasymcdot}\ \isaconst{lvw{\isacharunderscore}{\kern0pt}GP}\ \isavar{w}\ \isavar{x}{\isacharparenright}{\kern0pt}}%
}%
\SNIP{SIGA-Paper-Statements:thm:lvw-TOUT-lv-0}{%
\isakeywordONE{thm}\isamarkupfalse%
\ lvw{\isacharunderscore}{\kern0pt}TOUT{\isacharunderscore}{\kern0pt}lv%
\isanewline%
}%
\SNIP{SIGA-Paper-Statements:thm:lvw-TOUT-lv-1}{%
\isa{{\isasymlbrakk}\isaconst{wfcW}\ {\isacharparenleft}{\kern0pt}\isaconst{wftx}\ {\isacharbraceleft}{\kern0pt}{\isadigit{1}}{\isadigit{0}}{\isacharcomma}{\kern0pt}\ {\isadigit{1}}{\isadigit{1}}{\isacharbraceright}{\kern0pt}{\isacharparenright}{\kern0pt}\ \isavar{{\isasymGamma}}{\isacharsemicolon}{\kern0pt}\ \isaconst{wft}\ \isavar{w}{\isacharsemicolon}{\kern0pt}\ \isaconst{prf{\isacharunderscore}{\kern0pt}derives{\isachardot}{\kern0pt}entails}\ {\isacharparenleft}{\kern0pt}\isaconst{sri{\isacharunderscore}{\kern0pt}host{\isachardot}{\kern0pt}sri{\isacharunderscore}{\kern0pt}derives}\ {\isacharbraceleft}{\kern0pt}{\isadigit{1}}{\isadigit{0}}{\isacharcomma}{\kern0pt}\ {\isadigit{1}}{\isadigit{1}}{\isacharbraceright}{\kern0pt}\ \isaconst{lvnAr}\ {\isacharparenleft}{\kern0pt}\isaconst{lvnAnte}\ \isaconst{lvnKU}\ \isaconst{lvnKH}{\isacharparenright}{\kern0pt}\ {\isacharparenleft}{\kern0pt}\isaconst{sri{\isacharunderscore}{\kern0pt}tab{\isachardot}{\kern0pt}sgf{\isacharunderscore}{\kern0pt}gfix}\ {\isacharbraceleft}{\kern0pt}{\isadigit{1}}{\isadigit{0}}{\isacharcomma}{\kern0pt}\ {\isadigit{1}}{\isadigit{1}}{\isacharbraceright}{\kern0pt}\ \isaconst{lvnAr}{\isacharparenright}{\kern0pt}\ {\isacharparenleft}{\kern0pt}{\isasymlambda}{\isacharunderscore}{\kern0pt}\ {\isacharunderscore}{\kern0pt}{\isachardot}{\kern0pt}\ {\isacharbrackleft}{\kern0pt}{\isacharbrackright}{\kern0pt}{\isacharparenright}{\kern0pt}{\isacharparenright}{\kern0pt}\ \isavar{{\isasymGamma}}\ {\isacharparenleft}{\kern0pt}\isavar{w}\ \isactrlbold N{\isacharparenright}{\kern0pt}{\isacharsemicolon}{\kern0pt}\ \isaconst{prf{\isacharunderscore}{\kern0pt}derives{\isachardot}{\kern0pt}entails}\ {\isacharparenleft}{\kern0pt}\isaconst{sri{\isacharunderscore}{\kern0pt}host{\isachardot}{\kern0pt}sri{\isacharunderscore}{\kern0pt}derives}\ {\isacharbraceleft}{\kern0pt}{\isadigit{1}}{\isadigit{0}}{\isacharcomma}{\kern0pt}\ {\isadigit{1}}{\isadigit{1}}{\isacharbraceright}{\kern0pt}\ \isaconst{lvnAr}\ {\isacharparenleft}{\kern0pt}\isaconst{lvnAnte}\ \isaconst{lvnKU}\ \isaconst{lvnKH}{\isacharparenright}{\kern0pt}\ {\isacharparenleft}{\kern0pt}\isaconst{sri{\isacharunderscore}{\kern0pt}tab{\isachardot}{\kern0pt}sgf{\isacharunderscore}{\kern0pt}gfix}\ {\isacharbraceleft}{\kern0pt}{\isadigit{1}}{\isadigit{0}}{\isacharcomma}{\kern0pt}\ {\isadigit{1}}{\isadigit{1}}{\isacharbraceright}{\kern0pt}\ \isaconst{lvnAr}{\isacharparenright}{\kern0pt}\ {\isacharparenleft}{\kern0pt}{\isasymlambda}{\isacharunderscore}{\kern0pt}\ {\isacharunderscore}{\kern0pt}{\isachardot}{\kern0pt}\ {\isacharbrackleft}{\kern0pt}{\isacharbrackright}{\kern0pt}{\isacharparenright}{\kern0pt}{\isacharparenright}{\kern0pt}\ \isavar{{\isasymGamma}}\ {\isacharparenleft}{\kern0pt}\isavar{x}\ \isactrlbold N{\isacharparenright}{\kern0pt}{\isacharsemicolon}{\kern0pt}\ \isaconst{prf{\isacharunderscore}{\kern0pt}derives{\isachardot}{\kern0pt}entails}\ {\isacharparenleft}{\kern0pt}\isaconst{sri{\isacharunderscore}{\kern0pt}host{\isachardot}{\kern0pt}sri{\isacharunderscore}{\kern0pt}derives}\ {\isacharbraceleft}{\kern0pt}{\isadigit{1}}{\isadigit{0}}{\isacharcomma}{\kern0pt}\ {\isadigit{1}}{\isadigit{1}}{\isacharbraceright}{\kern0pt}\ \isaconst{lvnAr}\ {\isacharparenleft}{\kern0pt}\isaconst{lvnAnte}\ \isaconst{lvnKU}\ \isaconst{lvnKH}{\isacharparenright}{\kern0pt}\ {\isacharparenleft}{\kern0pt}\isaconst{sri{\isacharunderscore}{\kern0pt}tab{\isachardot}{\kern0pt}sgf{\isacharunderscore}{\kern0pt}gfix}\ {\isacharbraceleft}{\kern0pt}{\isadigit{1}}{\isadigit{0}}{\isacharcomma}{\kern0pt}\ {\isadigit{1}}{\isadigit{1}}{\isacharbraceright}{\kern0pt}\ \isaconst{lvnAr}{\isacharparenright}{\kern0pt}\ {\isacharparenleft}{\kern0pt}{\isasymlambda}{\isacharunderscore}{\kern0pt}\ {\isacharunderscore}{\kern0pt}{\isachardot}{\kern0pt}\ {\isacharbrackleft}{\kern0pt}{\isacharbrackright}{\kern0pt}{\isacharparenright}{\kern0pt}{\isacharparenright}{\kern0pt}\ \isavar{{\isasymGamma}}\ {\isacharparenleft}{\kern0pt}\isaconst{lvnTO}\ \isaconst{lvnKU}\ \isaconst{lvnKH}\ \isavar{w}\ \isactrlbold {\isasymcdot}\ \isaconst{lvw{\isacharunderscore}{\kern0pt}GP}\ \isavar{w}\ \isavar{x}{\isacharparenright}{\kern0pt}{\isasymrbrakk}\ {\isasymLongrightarrow}\ \isaconst{prf{\isacharunderscore}{\kern0pt}derives{\isachardot}{\kern0pt}entails}\ {\isacharparenleft}{\kern0pt}\isaconst{sri{\isacharunderscore}{\kern0pt}host{\isachardot}{\kern0pt}sri{\isacharunderscore}{\kern0pt}derives}\ {\isacharbraceleft}{\kern0pt}{\isadigit{1}}{\isadigit{0}}{\isacharcomma}{\kern0pt}\ {\isadigit{1}}{\isadigit{1}}{\isacharbraceright}{\kern0pt}\ \isaconst{lvnAr}\ {\isacharparenleft}{\kern0pt}\isaconst{lvnAnte}\ \isaconst{lvnKU}\ \isaconst{lvnKH}{\isacharparenright}{\kern0pt}\ {\isacharparenleft}{\kern0pt}\isaconst{sri{\isacharunderscore}{\kern0pt}tab{\isachardot}{\kern0pt}sgf{\isacharunderscore}{\kern0pt}gfix}\ {\isacharbraceleft}{\kern0pt}{\isadigit{1}}{\isadigit{0}}{\isacharcomma}{\kern0pt}\ {\isadigit{1}}{\isadigit{1}}{\isacharbraceright}{\kern0pt}\ \isaconst{lvnAr}{\isacharparenright}{\kern0pt}\ {\isacharparenleft}{\kern0pt}{\isasymlambda}{\isacharunderscore}{\kern0pt}\ {\isacharunderscore}{\kern0pt}{\isachardot}{\kern0pt}\ {\isacharbrackleft}{\kern0pt}{\isacharbrackright}{\kern0pt}{\isacharparenright}{\kern0pt}{\isacharparenright}{\kern0pt}\ \isavar{{\isasymGamma}}\ {\isacharparenleft}{\kern0pt}\isaconst{lvnTO}\ \isaconst{lvnKU}\ \isaconst{lvnKH}\ \isavar{w}\ \isactrlbold {\isasymcdot}\ \isavar{x}{\isacharparenright}{\kern0pt}}%
}%
\SNIP{SIGA-Paper-Statements:thm:lvnOK-le-0}{%
\isakeywordONE{thm}\isamarkupfalse%
\ lvnOK{\isacharunderscore}{\kern0pt}le%
\isanewline%
}%
\SNIP{SIGA-Paper-Statements:thm:lvnOK-le-1}{%
\isa{{\isasymlbrakk}\isavar{m}\ {\isasymle}\ \isavar{n}{\isacharsemicolon}{\kern0pt}\ \isaconst{lvnOK}\ \isavar{bd}\ \isavar{n}{\isasymrbrakk}\ {\isasymLongrightarrow}\ \isaconst{lvnOK}\ \isavar{bd}\ \isavar{m}}%
}%
\SNIP{SIGA-Paper-Statements:thm:lvn-closed-0}{%
\isakeywordONE{thm}\isamarkupfalse%
\ lvn{\isacharunderscore}{\kern0pt}closed%
\isanewline%
}%
\SNIP{SIGA-Paper-Statements:thm:lvn-closed-1}{%
\isa{\isaconst{Syntax{\isacharunderscore}{\kern0pt}Term{\isachardot}{\kern0pt}closed}\ \isaconst{lvnKU}\isasep\isanewline
}%
\SNIP{SIGA-Paper-Statements:thm:lvn-closed-2}{%
\isaconst{Syntax{\isacharunderscore}{\kern0pt}Term{\isachardot}{\kern0pt}closed}\ \isaconst{lvnKH}}%
}%
\SNIP{SIGA-Paper-Statements:thm:lvn-wft-0}{%
\isakeywordONE{thm}\isamarkupfalse%
\ lvn{\isacharunderscore}{\kern0pt}wft
}%
\SNIP{SIGA-Paper-Statements:thm:lvn-hostv-0}{%
\isakeywordONE{thm}\isamarkupfalse%
\ lvn{\isacharunderscore}{\kern0pt}hostv%
\isanewline%
}%
\SNIP{SIGA-Paper-Statements:thm:lvn-hostv-1}{%
\isa{{\isasymlbrakk}\isaconst{Syntax{\isacharunderscore}{\kern0pt}Term{\isachardot}{\kern0pt}closed}\ \isavar{KU}{\isacharsemicolon}{\kern0pt}\ \isaconst{Syntax{\isacharunderscore}{\kern0pt}Term{\isachardot}{\kern0pt}closed}\ \isavar{KH}{\isacharsemicolon}{\kern0pt}\ \isaconst{wft}\ \isavar{KU}{\isacharsemicolon}{\kern0pt}\ \isaconst{wft}\ \isavar{KH}{\isasymrbrakk}\ {\isasymLongrightarrow}\ \isaconst{sgf{\isacharunderscore}{\kern0pt}hostv}\ \isaconst{sri{\isacharunderscore}{\kern0pt}nlt}\ \isaconst{sri{\isacharunderscore}{\kern0pt}nR}\ {\isacharbraceleft}{\kern0pt}{\isadigit{1}}{\isadigit{0}}{\isacharcomma}{\kern0pt}\ {\isadigit{1}}{\isadigit{1}}{\isacharbraceright}{\kern0pt}\ \isaconst{lvnAr}\ \isaconst{lvnLv}\ {\isacharparenleft}{\kern0pt}\isaconst{lvnAnte}\ \isavar{KU}\ \isavar{KH}{\isacharparenright}{\kern0pt}}%
}%
\SNIP{SIGA-Paper-Statements:thm:lvn-TO-num-0}{%
\isakeywordONE{thm}\isamarkupfalse%
\ lvn{\isacharunderscore}{\kern0pt}TO{\isacharunderscore}{\kern0pt}num%
\isanewline%
}%
\SNIP{SIGA-Paper-Statements:thm:lvn-TO-num-1}{%
\isa{\isaconst{lvnTO}\ \isavar{KU}\ \isavar{KH}\ {\isacharparenleft}{\kern0pt}\isactrlbold n\isavar{a}{\isacharparenright}{\kern0pt}\ {\isacharequal}{\kern0pt}\ \isaconst{lvnT}\ \isavar{KU}\ \isavar{KH}\ \isavar{a}}%
}%
\SNIP{SIGA-Paper-Statements:thm:lvbd-SinB-0-0}{%
\isakeywordONE{thm}\isamarkupfalse%
\ lvbd{\isacharunderscore}{\kern0pt}SinB{\isacharunderscore}{\kern0pt}{\isadigit{0}}%
\isanewline%
}%
\SNIP{SIGA-Paper-Statements:thm:lvbd-SinB-0-1}{%
\isa{\isaconst{wfcW}\ {\isacharparenleft}{\kern0pt}\isaconst{wftx}\ {\isacharbraceleft}{\kern0pt}{\isadigit{1}}{\isadigit{0}}{\isacharcomma}{\kern0pt}\ {\isadigit{1}}{\isadigit{1}}{\isacharbraceright}{\kern0pt}{\isacharparenright}{\kern0pt}\ \isavar{{\isasymGamma}}\ {\isasymLongrightarrow}\ \isaconst{prf{\isacharunderscore}{\kern0pt}derives{\isachardot}{\kern0pt}entails}\ {\isacharparenleft}{\kern0pt}\isaconst{sri{\isacharunderscore}{\kern0pt}host{\isachardot}{\kern0pt}sri{\isacharunderscore}{\kern0pt}derives}\ {\isacharbraceleft}{\kern0pt}{\isadigit{1}}{\isadigit{0}}{\isacharcomma}{\kern0pt}\ {\isadigit{1}}{\isadigit{1}}{\isacharbraceright}{\kern0pt}\ \isaconst{lvnAr}\ {\isacharparenleft}{\kern0pt}\isaconst{lvnAnte}\ \isaconst{lvnKU}\ \isaconst{lvnKH}{\isacharparenright}{\kern0pt}\ {\isacharparenleft}{\kern0pt}\isaconst{sri{\isacharunderscore}{\kern0pt}tab{\isachardot}{\kern0pt}sgf{\isacharunderscore}{\kern0pt}gfix}\ {\isacharbraceleft}{\kern0pt}{\isadigit{1}}{\isadigit{0}}{\isacharcomma}{\kern0pt}\ {\isadigit{1}}{\isadigit{1}}{\isacharbraceright}{\kern0pt}\ \isaconst{lvnAr}{\isacharparenright}{\kern0pt}\ {\isacharparenleft}{\kern0pt}{\isasymlambda}{\isacharunderscore}{\kern0pt}\ {\isacharunderscore}{\kern0pt}{\isachardot}{\kern0pt}\ {\isacharbrackleft}{\kern0pt}{\isacharbrackright}{\kern0pt}{\isacharparenright}{\kern0pt}{\isacharparenright}{\kern0pt}\ \isavar{{\isasymGamma}}\ {\isacharparenleft}{\kern0pt}\isaconst{lvw{\isacharunderscore}{\kern0pt}SinBS}\ \isavar{b}{\isacharparenright}{\kern0pt}}%
}%
\SNIP{SIGA-Paper-Statements:thm:lvbd-SoutB-0-0}{%
\isakeywordONE{thm}\isamarkupfalse%
\ lvbd{\isacharunderscore}{\kern0pt}SoutB{\isacharunderscore}{\kern0pt}{\isadigit{0}}%
\isanewline%
}%
\SNIP{SIGA-Paper-Statements:thm:lvbd-SoutB-0-1}{%
\isa{\isaconst{wfcW}\ {\isacharparenleft}{\kern0pt}\isaconst{wftx}\ {\isacharbraceleft}{\kern0pt}{\isadigit{1}}{\isadigit{0}}{\isacharcomma}{\kern0pt}\ {\isadigit{1}}{\isadigit{1}}{\isacharbraceright}{\kern0pt}{\isacharparenright}{\kern0pt}\ \isavar{{\isasymGamma}}\ {\isasymLongrightarrow}\ \isaconst{prf{\isacharunderscore}{\kern0pt}derives{\isachardot}{\kern0pt}entails}\ {\isacharparenleft}{\kern0pt}\isaconst{sri{\isacharunderscore}{\kern0pt}host{\isachardot}{\kern0pt}sri{\isacharunderscore}{\kern0pt}derives}\ {\isacharbraceleft}{\kern0pt}{\isadigit{1}}{\isadigit{0}}{\isacharcomma}{\kern0pt}\ {\isadigit{1}}{\isadigit{1}}{\isacharbraceright}{\kern0pt}\ \isaconst{lvnAr}\ {\isacharparenleft}{\kern0pt}\isaconst{lvnAnte}\ \isaconst{lvnKU}\ \isaconst{lvnKH}{\isacharparenright}{\kern0pt}\ {\isacharparenleft}{\kern0pt}\isaconst{sri{\isacharunderscore}{\kern0pt}tab{\isachardot}{\kern0pt}sgf{\isacharunderscore}{\kern0pt}gfix}\ {\isacharbraceleft}{\kern0pt}{\isadigit{1}}{\isadigit{0}}{\isacharcomma}{\kern0pt}\ {\isadigit{1}}{\isadigit{1}}{\isacharbraceright}{\kern0pt}\ \isaconst{lvnAr}{\isacharparenright}{\kern0pt}\ {\isacharparenleft}{\kern0pt}{\isasymlambda}{\isacharunderscore}{\kern0pt}\ {\isacharunderscore}{\kern0pt}{\isachardot}{\kern0pt}\ {\isacharbrackleft}{\kern0pt}{\isacharbrackright}{\kern0pt}{\isacharparenright}{\kern0pt}{\isacharparenright}{\kern0pt}\ \isavar{{\isasymGamma}}\ {\isacharparenleft}{\kern0pt}\isaconst{lvw{\isacharunderscore}{\kern0pt}SoutBS}\ \isavar{b}{\isacharparenright}{\kern0pt}}%
}%
\SNIP{SIGA-Paper-Statements:context:sri-tab-re+7-0}{%
\isakeywordONE{context}\isamarkupfalse%
\ sri{\isacharunderscore}{\kern0pt}tab{\isacharunderscore}{\kern0pt}re%
}%
\SNIP{SIGA-Paper-Statements:thm:lvn-hostLGB-fires-iff-0}{%
\isakeywordONE{thm}\isamarkupfalse%
\ lvn{\isacharunderscore}{\kern0pt}hostLGB{\isacharunderscore}{\kern0pt}fires{\isacharunderscore}{\kern0pt}iff%
\isanewline%
}%
\SNIP{SIGA-Paper-Statements:thm:lvn-hostLGB-fires-iff-1}{%
\isa{{\isasymlbrakk}\isaconst{c{\isadigit{3}}x{\isacharunderscore}{\kern0pt}ix}\ \isafree{slt}\ \isafree{sR}\ \isafree{E}\ \isafree{ar}\ \isafree{lv}\ \isafree{ante}\ \isavar{Mi}\ \isavar{Ar}\ \isavar{Tm}{\isacharsemicolon}{\kern0pt}\ \isafree{E}\ {\isasymsubseteq}\ {\isacharbraceleft}{\kern0pt}{\isadigit{1}}{\isadigit{0}}{\isacharcomma}{\kern0pt}\ {\isadigit{1}}{\isadigit{1}}{\isacharbraceright}{\kern0pt}{\isacharsemicolon}{\kern0pt}\ {\isasymAnd}\isabound{k}{\isachardot}{\kern0pt}\ \isabound{k}\ {\isasymin}\ \isafree{E}\ {\isasymLongrightarrow}\ {\isadigit{0}}\ {\isacharless}{\kern0pt}\ \isafree{ar}\ \isabound{k}{\isasymrbrakk}\ {\isasymLongrightarrow}\ {\isacharparenleft}{\kern0pt}\isaconst{pr{\isadigit{2}}fi}\ {\isacharparenleft}{\kern0pt}\isaconst{drvChkIdxG}\ {\isacharparenleft}{\kern0pt}\isaconst{hostLG}\ \isavar{Mi}\ \isavar{Ar}\ \isavar{Tm}\ {\isacharparenleft}{\kern0pt}\isaconst{hostLx}\ \isavar{Mi}\ {\isacharparenleft}{\kern0pt}\isaconst{chkGfixXIdx}\ {\isacharparenleft}{\kern0pt}\isaconst{miG}\ \isavar{Mi}{\isacharparenright}{\kern0pt}\ \isavar{Ar}\ {\isacharparenleft}{\kern0pt}\isaconst{wftXdIdx}\ {\isacharparenleft}{\kern0pt}\isaconst{miG}\ \isavar{Mi}{\isacharparenright}{\kern0pt}{\isacharparenright}{\kern0pt}{\isacharparenright}{\kern0pt}{\isacharparenright}{\kern0pt}\ {\isacharparenleft}{\kern0pt}\isaconst{chkSriIBIdx}\ \isavar{Mi}\ \isavar{Ar}\ \isavar{Tm}\ \isavar{a}{\isacharparenright}{\kern0pt}{\isacharparenright}{\kern0pt}{\isacharparenright}{\kern0pt}\ {\isasymlangle}{\isasymlbrace}\isavar{P}{\isasymrbrace}{\isacharcomma}{\kern0pt}{\isasymlbrace}\isavar{{\isasymGamma}}{\isasymrbrace}{\isasymrangle}\ {\isasymlbrace}\isavar{c}{\isasymrbrace}\ {\isasymnoteq}\ {\isadigit{0}}{\isacharparenright}{\kern0pt}\ {\isacharequal}{\kern0pt}\ \isaconst{sri{\isacharunderscore}{\kern0pt}host{\isachardot}{\kern0pt}sri{\isacharunderscore}{\kern0pt}derives}\ \isafree{E}\ \isafree{ar}\ \isafree{ante}\ \isaconst{sgf{\isacharunderscore}{\kern0pt}gfix}\ {\isacharparenleft}{\kern0pt}\isaconst{lvnB}\ \isavar{a}{\isacharparenright}{\kern0pt}\ \isavar{P}\ \isavar{{\isasymGamma}}\ \isavar{c}}%
}%
\SNIP{SIGA-Paper-Statements:thm:lvn-goedel2-hostB-0}{%
\isakeywordONE{thm}\isamarkupfalse%
\ lvn{\isacharunderscore}{\kern0pt}goedel{\isadigit{2}}{\isacharunderscore}{\kern0pt}hostB%
\isanewline%
}%
\SNIP{SIGA-Paper-Statements:thm:lvn-goedel2-hostB-1}{%
\isa{{\isasymlbrakk}\isaconst{c{\isadigit{3}}x{\isacharunderscore}{\kern0pt}ix}\ \isafree{slt}\ \isafree{sR}\ \isafree{E}\ \isafree{ar}\ \isafree{lv}\ \isafree{ante}\ \isavar{Mi}\ \isavar{Ar}\ \isavar{Tm}{\isacharsemicolon}{\kern0pt}\ \isafree{E}\ {\isasymsubseteq}\ {\isacharbraceleft}{\kern0pt}{\isadigit{1}}{\isadigit{0}}{\isacharcomma}{\kern0pt}\ {\isadigit{1}}{\isadigit{1}}{\isacharbraceright}{\kern0pt}{\isacharsemicolon}{\kern0pt}\ {\isasymAnd}\isabound{k}{\isachardot}{\kern0pt}\ \isabound{k}\ {\isasymin}\ \isafree{E}\ {\isasymLongrightarrow}\ {\isadigit{0}}\ {\isacharless}{\kern0pt}\ \isafree{ar}\ \isabound{k}{\isacharsemicolon}{\kern0pt}\ {\isasymnot}\ \isaconst{prf{\isacharunderscore}{\kern0pt}derives{\isachardot}{\kern0pt}entails}\ {\isacharparenleft}{\kern0pt}\isaconst{sri{\isacharunderscore}{\kern0pt}host{\isachardot}{\kern0pt}sri{\isacharunderscore}{\kern0pt}derives}\ \isafree{E}\ \isafree{ar}\ \isafree{ante}\ \isaconst{sgf{\isacharunderscore}{\kern0pt}gfix}\ {\isacharparenleft}{\kern0pt}\isaconst{lvnB}\ \isavar{a}{\isacharparenright}{\kern0pt}{\isacharparenright}{\kern0pt}\ {\isasymemptyset}\ {\isacharparenleft}{\kern0pt}\isactrlbold {\isadigit{0}}\ \isactrlbold {\isacharequal}{\kern0pt}\ \isactrlbold n{\isadigit{1}}{\isacharparenright}{\kern0pt}{\isasymrbrakk}\ {\isasymLongrightarrow}\ {\isasymnot}\ \isaconst{prf{\isacharunderscore}{\kern0pt}derives{\isachardot}{\kern0pt}entails}\ {\isacharparenleft}{\kern0pt}\isaconst{sri{\isacharunderscore}{\kern0pt}host{\isachardot}{\kern0pt}sri{\isacharunderscore}{\kern0pt}derives}\ \isafree{E}\ \isafree{ar}\ \isafree{ante}\ \isaconst{sgf{\isacharunderscore}{\kern0pt}gfix}\ {\isacharparenleft}{\kern0pt}\isaconst{lvnB}\ \isavar{a}{\isacharparenright}{\kern0pt}{\isacharparenright}{\kern0pt}\ {\isasymemptyset}\ {\isacharparenleft}{\kern0pt}\isactrlbold A\ \isactrlbold {\isasymcdot}\ {\isacharparenleft}{\kern0pt}\isactrlbold {\isasymlambda}{\isacharparenleft}{\kern0pt}\isactrlbold {\isasymnot}\isaconst{iChkD}\ {\isacharparenleft}{\kern0pt}\isaconst{drvChkIdxG}\ {\isacharparenleft}{\kern0pt}\isaconst{hostLG}\ \isavar{Mi}\ \isavar{Ar}\ \isavar{Tm}\ {\isacharparenleft}{\kern0pt}\isaconst{hostLx}\ \isavar{Mi}\ {\isacharparenleft}{\kern0pt}\isaconst{chkGfixXIdx}\ {\isacharparenleft}{\kern0pt}\isaconst{miG}\ \isavar{Mi}{\isacharparenright}{\kern0pt}\ \isavar{Ar}\ {\isacharparenleft}{\kern0pt}\isaconst{wftXdIdx}\ {\isacharparenleft}{\kern0pt}\isaconst{miG}\ \isavar{Mi}{\isacharparenright}{\kern0pt}{\isacharparenright}{\kern0pt}{\isacharparenright}{\kern0pt}{\isacharparenright}{\kern0pt}\ {\isacharparenleft}{\kern0pt}\isaconst{chkSriIBIdx}\ \isavar{Mi}\ \isavar{Ar}\ \isavar{Tm}\ \isavar{a}{\isacharparenright}{\kern0pt}{\isacharparenright}{\kern0pt}{\isacharparenright}{\kern0pt}\ \isactrlbold v\isactrlsub {\isadigit{0}}\ \isaconst{cEq{\isadigit{0}}{\isadigit{1}}}{\isacharparenright}{\kern0pt}{\isacharparenright}{\kern0pt}{\isacharparenright}{\kern0pt}}%
}%
\SNIP{SIGA-Paper-Statements:thm:c3x-hostLG-iff-bnd-0}{%
\isakeywordONE{thm}\isamarkupfalse%
\ c{\isadigit{3}}x{\isacharunderscore}{\kern0pt}hostLG{\isacharunderscore}{\kern0pt}iff{\isacharunderscore}{\kern0pt}bnd%
\isanewline%
}%
\SNIP{SIGA-Paper-Statements:thm:c3x-hostLG-iff-bnd-1}{%
\isa{{\isasymlbrakk}\isaconst{c{\isadigit{3}}x{\isacharunderscore}{\kern0pt}ix}\ \isafree{slt}\ \isafree{sR}\ \isafree{E}\ \isafree{ar}\ \isafree{lv}\ \isafree{ante}\ \isavar{Mi}\ \isavar{Ar}\ \isavar{Tm}{\isacharsemicolon}{\kern0pt}\ {\isasymAnd}\isabound{P}\ \isabound{{\isasymGamma}}\ \isabound{c}{\isachardot}{\kern0pt}\ {\isacharparenleft}{\kern0pt}{\isasymexists}\isabound{F}{\isasymin}\isaconst{set}\ \isavar{Lx}{\isachardot}{\kern0pt}\ \isaconst{pr{\isadigit{2}}fi}\ \isabound{F}\ {\isasymlangle}{\isasymlbrace}\isabound{P}{\isasymrbrace}{\isacharcomma}{\kern0pt}{\isasymlbrace}\isabound{{\isasymGamma}}{\isasymrbrace}{\isasymrangle}\ {\isasymlbrace}\isabound{c}{\isasymrbrace}\ {\isasymnoteq}\ {\isadigit{0}}{\isacharparenright}{\kern0pt}\ {\isacharequal}{\kern0pt}\ \isaconst{c{\isadigit{3}}x{\isacharunderscore}{\kern0pt}resid}\ \isabound{P}\ \isabound{{\isasymGamma}}\ \isabound{c}{\isacharsemicolon}{\kern0pt}\ {\isasymAnd}\isabound{P}\ \isabound{{\isasymGamma}}\ \isabound{c}{\isachardot}{\kern0pt}\ {\isacharparenleft}{\kern0pt}\isaconst{pr{\isadigit{2}}fi}\ \isavar{I}\ {\isasymlangle}{\isasymlbrace}\isabound{P}{\isasymrbrace}{\isacharcomma}{\kern0pt}{\isasymlbrace}\isabound{{\isasymGamma}}{\isasymrbrace}{\isasymrangle}\ {\isasymlbrace}\isabound{c}{\isasymrbrace}\ {\isasymnoteq}\ {\isadigit{0}}{\isacharparenright}{\kern0pt}\ {\isacharequal}{\kern0pt}\ \isaconst{sri{\isacharunderscore}{\kern0pt}IB}\ \isavar{bnd}\ \isabound{P}\ \isabound{{\isasymGamma}}\ \isabound{c}{\isasymrbrakk}\ {\isasymLongrightarrow}\ {\isacharparenleft}{\kern0pt}\isaconst{pr{\isadigit{2}}fi}\ {\isacharparenleft}{\kern0pt}\isaconst{drvChkIdxG}\ {\isacharparenleft}{\kern0pt}\isaconst{hostLG}\ \isavar{Mi}\ \isavar{Ar}\ \isavar{Tm}\ \isavar{Lx}\ \isavar{I}{\isacharparenright}{\kern0pt}{\isacharparenright}{\kern0pt}\ {\isasymlangle}{\isasymlbrace}\isavar{P}{\isasymrbrace}{\isacharcomma}{\kern0pt}{\isasymlbrace}\isavar{{\isasymGamma}}{\isasymrbrace}{\isasymrangle}\ {\isasymlbrace}\isavar{c}{\isasymrbrace}\ {\isasymnoteq}\ {\isadigit{0}}{\isacharparenright}{\kern0pt}\ {\isacharequal}{\kern0pt}\ \isaconst{sri{\isacharunderscore}{\kern0pt}host{\isachardot}{\kern0pt}sri{\isacharunderscore}{\kern0pt}derives}\ \isafree{E}\ \isafree{ar}\ \isafree{ante}\ \isaconst{sgf{\isacharunderscore}{\kern0pt}gfix}\ \isavar{bnd}\ \isavar{P}\ \isavar{{\isasymGamma}}\ \isavar{c}}%
}%
\SNIP{SIGA-Paper-Statements:thm:c3x-hostLx-fires-iff-0}{%
\isakeywordONE{thm}\isamarkupfalse%
\ c{\isadigit{3}}x{\isacharunderscore}{\kern0pt}hostLx{\isacharunderscore}{\kern0pt}fires{\isacharunderscore}{\kern0pt}iff%
\isanewline%
}%
\SNIP{SIGA-Paper-Statements:thm:c3x-hostLx-fires-iff-1}{%
\isa{{\isasymlbrakk}\isaconst{c{\isadigit{3}}x{\isacharunderscore}{\kern0pt}ix}\ \isafree{slt}\ \isafree{sR}\ \isafree{E}\ \isafree{ar}\ \isafree{lv}\ \isafree{ante}\ \isavar{Mi}\ \isavar{Ar}\ \isavar{Tm}{\isacharsemicolon}{\kern0pt}\ {\isasymAnd}\isabound{P}\ \isabound{{\isasymGamma}}\ \isabound{c}{\isachardot}{\kern0pt}\ {\isacharparenleft}{\kern0pt}\isaconst{pr{\isadigit{2}}fi}\ \isavar{Fg}\ {\isasymlangle}{\isasymlbrace}\isabound{P}{\isasymrbrace}{\isacharcomma}{\kern0pt}{\isasymlbrace}\isabound{{\isasymGamma}}{\isasymrbrace}{\isasymrangle}\ {\isasymlbrace}\isabound{c}{\isasymrbrace}\ {\isasymnoteq}\ {\isadigit{0}}{\isacharparenright}{\kern0pt}\ {\isacharequal}{\kern0pt}\ \isaconst{sgf{\isacharunderscore}{\kern0pt}gfix}\ \isabound{P}\ \isabound{{\isasymGamma}}\ \isabound{c}{\isasymrbrakk}\ {\isasymLongrightarrow}\ {\isacharparenleft}{\kern0pt}\isaconst{pr{\isadigit{2}}fi}\ {\isacharparenleft}{\kern0pt}\isaconst{drvChkIdxG}\ {\isacharparenleft}{\kern0pt}\isaconst{hostL}\ \isavar{Mi}\ \isavar{Ar}\ \isavar{Tm}\ {\isacharparenleft}{\kern0pt}\isaconst{hostLx}\ \isavar{Mi}\ \isavar{Fg}{\isacharparenright}{\kern0pt}{\isacharparenright}{\kern0pt}{\isacharparenright}{\kern0pt}\ {\isasymlangle}{\isasymlbrace}\isavar{P}{\isasymrbrace}{\isacharcomma}{\kern0pt}{\isasymlbrace}\isavar{{\isasymGamma}}{\isasymrbrace}{\isasymrangle}\ {\isasymlbrace}\isavar{c}{\isasymrbrace}\ {\isasymnoteq}\ {\isadigit{0}}{\isacharparenright}{\kern0pt}\ {\isacharequal}{\kern0pt}\ \isaconst{sri{\isacharunderscore}{\kern0pt}host{\isachardot}{\kern0pt}sri{\isacharunderscore}{\kern0pt}derives}\ \isafree{E}\ \isafree{ar}\ \isafree{ante}\ \isaconst{sgf{\isacharunderscore}{\kern0pt}gfix}\ {\isacharparenleft}{\kern0pt}{\isasymlambda}{\isacharunderscore}{\kern0pt}\ {\isacharunderscore}{\kern0pt}{\isachardot}{\kern0pt}\ {\isacharbrackleft}{\kern0pt}{\isacharbrackright}{\kern0pt}{\isacharparenright}{\kern0pt}\ \isavar{P}\ \isavar{{\isasymGamma}}\ \isavar{c}}%
}%
\SNIP{SIGA-Paper-Statements:context:sri-host+13-0}{%
\isakeywordONE{context}\isamarkupfalse%
\ sri{\isacharunderscore}{\kern0pt}host%
}%
\SNIP{SIGA-Paper-Statements:thm:c3x-entB-bnd-mono-0}{%
\isakeywordONE{thm}\isamarkupfalse%
\ c{\isadigit{3}}x{\isacharunderscore}{\kern0pt}entB{\isacharunderscore}{\kern0pt}bnd{\isacharunderscore}{\kern0pt}mono%
\isanewline%
}%
\SNIP{SIGA-Paper-Statements:thm:c3x-entB-bnd-mono-1}{%
\isa{{\isasymlbrakk}{\isasymAnd}\isabound{k}\ \isabound{ts}\ \isabound{{\isasymphi}}\ \isabound{{\isasymGamma}}{\isachardot}{\kern0pt}\ {\isasymlbrakk}\isabound{k}\ {\isasymin}\ \isafree{E}{\isacharsemicolon}{\kern0pt}\ \isaconst{length}\ \isabound{ts}\ {\isacharequal}{\kern0pt}\ \isafree{ar}\ \isabound{k}{\isacharsemicolon}{\kern0pt}\ {\isasymforall}\isabound{t}{\isasymin}\isaconst{set}\ \isabound{ts}{\isachardot}{\kern0pt}\ \isaconst{prf{\isacharunderscore}{\kern0pt}derives{\isachardot}{\kern0pt}entails}\ {\isacharparenleft}{\kern0pt}\isaconst{sri{\isacharunderscore}{\kern0pt}host{\isachardot}{\kern0pt}sri{\isacharunderscore}{\kern0pt}derives}\ \isafree{E}\ \isafree{ar}\ \isafree{ante}\ \isafree{X}\ \isavar{bnd{\isadigit{2}}{\isachardot}{\kern0pt}{\isadigit{0}}}{\isacharparenright}{\kern0pt}\ \isabound{{\isasymGamma}}\ {\isacharparenleft}{\kern0pt}\isabound{t}\ \isactrlbold N{\isacharparenright}{\kern0pt}{\isacharsemicolon}{\kern0pt}\ {\isasymforall}\isabound{{\isasympsi}}{\isasymin}\isaconst{set}\ {\isacharparenleft}{\kern0pt}\isavar{bnd{\isadigit{1}}{\isachardot}{\kern0pt}{\isadigit{0}}}\ \isabound{k}\ \isabound{ts}{\isacharparenright}{\kern0pt}{\isachardot}{\kern0pt}\ \isaconst{prf{\isacharunderscore}{\kern0pt}derives{\isachardot}{\kern0pt}entails}\ {\isacharparenleft}{\kern0pt}\isaconst{sri{\isacharunderscore}{\kern0pt}host{\isachardot}{\kern0pt}sri{\isacharunderscore}{\kern0pt}derives}\ \isafree{E}\ \isafree{ar}\ \isafree{ante}\ \isafree{X}\ \isavar{bnd{\isadigit{2}}{\isachardot}{\kern0pt}{\isadigit{0}}}{\isacharparenright}{\kern0pt}\ \isabound{{\isasymGamma}}\ \isabound{{\isasympsi}}{\isacharsemicolon}{\kern0pt}\ \isabound{{\isasymphi}}\ {\isasymin}\ \isaconst{set}\ {\isacharparenleft}{\kern0pt}\isavar{bnd{\isadigit{2}}{\isachardot}{\kern0pt}{\isadigit{0}}}\ \isabound{k}\ \isabound{ts}{\isacharparenright}{\kern0pt}{\isasymrbrakk}\ {\isasymLongrightarrow}\ \isaconst{prf{\isacharunderscore}{\kern0pt}derives{\isachardot}{\kern0pt}entails}\ {\isacharparenleft}{\kern0pt}\isaconst{sri{\isacharunderscore}{\kern0pt}host{\isachardot}{\kern0pt}sri{\isacharunderscore}{\kern0pt}derives}\ \isafree{E}\ \isafree{ar}\ \isafree{ante}\ \isafree{X}\ \isavar{bnd{\isadigit{2}}{\isachardot}{\kern0pt}{\isadigit{0}}}{\isacharparenright}{\kern0pt}\ \isabound{{\isasymGamma}}\ \isabound{{\isasymphi}}{\isacharsemicolon}{\kern0pt}\ \isaconst{prf{\isacharunderscore}{\kern0pt}derives{\isachardot}{\kern0pt}entails}\ {\isacharparenleft}{\kern0pt}\isaconst{sri{\isacharunderscore}{\kern0pt}host{\isachardot}{\kern0pt}sri{\isacharunderscore}{\kern0pt}derives}\ \isafree{E}\ \isafree{ar}\ \isafree{ante}\ \isafree{X}\ \isavar{bnd{\isadigit{1}}{\isachardot}{\kern0pt}{\isadigit{0}}}{\isacharparenright}{\kern0pt}\ \isavar{{\isasymGamma}}\ \isavar{c}{\isasymrbrakk}\ {\isasymLongrightarrow}\ \isaconst{prf{\isacharunderscore}{\kern0pt}derives{\isachardot}{\kern0pt}entails}\ {\isacharparenleft}{\kern0pt}\isaconst{sri{\isacharunderscore}{\kern0pt}host{\isachardot}{\kern0pt}sri{\isacharunderscore}{\kern0pt}derives}\ \isafree{E}\ \isafree{ar}\ \isafree{ante}\ \isafree{X}\ \isavar{bnd{\isadigit{2}}{\isachardot}{\kern0pt}{\isadigit{0}}}{\isacharparenright}{\kern0pt}\ \isavar{{\isasymGamma}}\ \isavar{c}}%
}%
\SNIP{SIGA-Paper-Statements:thm:sri-derivesB-sub-0}{%
\isakeywordONE{thm}\isamarkupfalse%
\ sri{\isacharunderscore}{\kern0pt}derivesB{\isacharunderscore}{\kern0pt}sub%
\isanewline%
}%
\SNIP{SIGA-Paper-Statements:thm:sri-derivesB-sub-1}{%
\isa{\isaconst{sri{\isacharunderscore}{\kern0pt}host{\isachardot}{\kern0pt}sri{\isacharunderscore}{\kern0pt}derives}\ \isafree{E}\ \isafree{ar}\ \isafree{ante}\ \isafree{X}\ \isavar{b}\ \isavar{P}\ \isavar{{\isasymGamma}}\ \isavar{c}\ {\isasymLongrightarrow}\ \isaconst{sri{\isacharunderscore}{\kern0pt}host{\isachardot}{\kern0pt}sri{\isacharunderscore}{\kern0pt}derives}\ \isafree{E}\ \isafree{ar}\ \isafree{ante}\ \isafree{X}\ {\isacharparenleft}{\kern0pt}{\isasymlambda}{\isacharunderscore}{\kern0pt}\ {\isacharunderscore}{\kern0pt}{\isachardot}{\kern0pt}\ {\isacharbrackleft}{\kern0pt}{\isacharbrackright}{\kern0pt}{\isacharparenright}{\kern0pt}\ \isavar{P}\ \isavar{{\isasymGamma}}\ \isavar{c}}%
}%
\SNIP{SIGA-Paper-Statements:context:c3x-ix+1-0}{%
\isakeywordONE{context}\isamarkupfalse%
\ c{\isadigit{3}}x{\isacharunderscore}{\kern0pt}ix%
}%
\SNIP{SIGA-Paper-Statements:thm:chkSriIB-correct-0}{%
\isakeywordONE{thm}\isamarkupfalse%
\ chkSriIB{\isacharunderscore}{\kern0pt}correct%
\isanewline%
}%
\SNIP{SIGA-Paper-Statements:thm:chkSriIB-correct-1}{%
\isa{{\isasymlbrakk}\isafree{E}\ {\isasymsubseteq}\ {\isacharbraceleft}{\kern0pt}{\isadigit{1}}{\isadigit{0}}{\isacharcomma}{\kern0pt}\ {\isadigit{1}}{\isadigit{1}}{\isacharbraceright}{\kern0pt}{\isacharsemicolon}{\kern0pt}\ {\isasymAnd}\isabound{k}{\isachardot}{\kern0pt}\ \isabound{k}\ {\isasymin}\ \isafree{E}\ {\isasymLongrightarrow}\ {\isadigit{0}}\ {\isacharless}{\kern0pt}\ \isafree{ar}\ \isabound{k}{\isasymrbrakk}\ {\isasymLongrightarrow}\ \isaconst{pr{\isadigit{2}}fi}\ {\isacharparenleft}{\kern0pt}\isaconst{chkSriIBIdx}\ \isafree{Mi}\ \isafree{Ar}\ \isafree{Tm}\ \isavar{a}{\isacharparenright}{\kern0pt}\ {\isasymlangle}{\isasymlbrace}\isavar{P}{\isasymrbrace}{\isacharcomma}{\kern0pt}{\isasymlbrace}\isavar{{\isasymGamma}}{\isasymrbrace}{\isasymrangle}\ {\isasymlbrace}\isavar{c}{\isasymrbrace}\ {\isacharequal}{\kern0pt}\ {\isasymlbrace}\isaconst{sri{\isacharunderscore}{\kern0pt}IB}\ {\isacharparenleft}{\kern0pt}\isaconst{lvnB}\ \isavar{a}{\isacharparenright}{\kern0pt}\ \isavar{P}\ \isavar{{\isasymGamma}}\ \isavar{c}{\isasymrbrace}}%
}%
\SNIP{SIGA-Paper-Statements:context:c3x-chkD-0}{%
\isakeywordONE{context}\isamarkupfalse%
\ c{\isadigit{3}}x{\isacharunderscore}{\kern0pt}chkD%
}%
\SNIP{SIGA-Paper-Statements:thm:c3x-faithfulD-0}{%
\isakeywordONE{thm}\isamarkupfalse%
\ c{\isadigit{3}}x{\isacharunderscore}{\kern0pt}faithfulD%
\isanewline%
}%
\SNIP{SIGA-Paper-Statements:thm:c3x-faithfulD-1}{%
\isa{{\isacharparenleft}{\kern0pt}{\isasymemptyset}\ {\isasymturnstile}\ \isaconst{iChkD}\ \isafree{Dt}\ {\isacharparenleft}{\kern0pt}\isactrlbold n{\isasymlbrace}\isavar{P}{\isasymrbrace}{\isacharparenright}{\kern0pt}\ {\isacharparenleft}{\kern0pt}\isactrlbold n{\isasymlbrace}\isavar{c}{\isasymrbrace}{\isacharparenright}{\kern0pt}{\isacharparenright}{\kern0pt}\ {\isacharequal}{\kern0pt}\ \isaconst{prf{\isacharunderscore}{\kern0pt}derives{\isachardot}{\kern0pt}proves}\ \isafree{Dr}\ \isavar{P}\ {\isasymemptyset}\ \isavar{c}}%
}%
\SNIP{SIGA-Paper-Statements:context:sgf-host+7-0}{%
\isakeywordONE{context}\isamarkupfalse%
\ sgf{\isacharunderscore}{\kern0pt}host%
}%
\SNIP{SIGA-Paper-Statements:thm:sc-acc-num-0}{%
\isakeywordONE{thm}\isamarkupfalse%
\ sc{\isacharunderscore}{\kern0pt}acc{\isacharunderscore}{\kern0pt}num%
\isanewline%
}%
\SNIP{SIGA-Paper-Statements:thm:sc-acc-num-1}{%
\isa{{\isasymlbrakk}\isaconst{wfcW}\ {\isacharparenleft}{\kern0pt}\isaconst{wftx}\ \isafree{E}{\isacharparenright}{\kern0pt}\ \isavar{{\isasymGamma}}{\isacharsemicolon}{\kern0pt}\ \isavar{{\isasymGamma}}\ {\isasymVdash}\ \isavar{z}\ \isactrlbold N{\isasymrbrakk}\ {\isasymLongrightarrow}\ \isavar{{\isasymGamma}}\ {\isasymturnstile}\ \isaconst{sri{\isacharunderscore}{\kern0pt}acc}\ \isaconst{sri{\isacharunderscore}{\kern0pt}ltR}\ \isactrlbold {\isasymcdot}\ \isavar{z}}%
}%
\SNIP{SIGA-Paper-Statements:context:rga+52-0}{%
\isakeywordONE{context}\isamarkupfalse%
\ rga%
}%
\SNIP{SIGA-Paper-Statements:thm:sri-gt-inst-0}{%
\isakeywordONE{thm}\isamarkupfalse%
\ sri{\isacharunderscore}{\kern0pt}gt{\isacharunderscore}{\kern0pt}inst%
\isanewline%
}%
\SNIP{SIGA-Paper-Statements:thm:sri-gt-inst-1}{%
\isa{{\isasymlbrakk}\isaconst{sri{\isacharunderscore}{\kern0pt}gt}\ \isavar{E}\ \isavar{rk}\ \isavar{ar}\ \isavar{r{\isadigit{0}}{\isachardot}{\kern0pt}{\isadigit{0}}}\ \isavar{l}\ \isavar{N}\ \isavar{M}\ \isavar{t}{\isacharsemicolon}{\kern0pt}\ \isavar{M}\ {\isasymsubseteq}\ \isavar{N}{\isacharsemicolon}{\kern0pt}\ \isavar{l}\ {\isasymnotin}\ \isavar{N}{\isacharsemicolon}{\kern0pt}\ \isaconst{sc{\isacharunderscore}{\kern0pt}gsc}\ \isavar{slt}\ \isavar{sR}\ \isavar{E}\ \isavar{rk}\ \isavar{ar}\ \isavar{r{\isadigit{0}}{\isachardot}{\kern0pt}{\isadigit{0}}}\ \isavar{l}\ \isavar{N}\ \isavar{{\isasymsigma}}\ \isavar{{\isasymbeta}}{\isacharsemicolon}{\kern0pt}\ \isaconst{sc{\isacharunderscore}{\kern0pt}hok}\ \isavar{slt}\ \isavar{sR}\ \isavar{E}\ \isavar{rk}\ \isavar{ar}\ \isavar{r{\isadigit{0}}{\isachardot}{\kern0pt}{\isadigit{0}}}\ \isavar{{\isasymbeta}}\ \isavar{F}\ \isavar{k}{\isacharsemicolon}{\kern0pt}\ \isaconst{Syntax{\isacharunderscore}{\kern0pt}Term{\isachardot}{\kern0pt}closed}\ {\isacharparenleft}{\kern0pt}\isavar{sR}\ \isavar{r{\isadigit{0}}{\isachardot}{\kern0pt}{\isadigit{0}}}{\isacharparenright}{\kern0pt}{\isasymrbrakk}\ {\isasymLongrightarrow}\ \isaconst{sri{\isacharunderscore}{\kern0pt}gd}\ \isavar{slt}\ \isavar{sR}\ \isavar{E}\ \isavar{rk}\ \isavar{ar}\ \isavar{r{\isadigit{0}}{\isachardot}{\kern0pt}{\isadigit{0}}}\ \isavar{{\isasymbeta}}\ \isavar{N}\ \isavar{M}\ {\isacharparenleft}{\kern0pt}\isavar{{\isasymsigma}}\ {\isasymdownharpoonleft}\ \isaconst{sc{\isacharunderscore}{\kern0pt}cs}\ \isavar{F}\ \isavar{t}{\isacharparenright}{\kern0pt}}%
}%
\SNIP{SIGA-Paper-Statements:thm:sri-ext-entails-0}{%
\isakeywordONE{thm}\isamarkupfalse%
\ sri{\isacharunderscore}{\kern0pt}ext{\isacharunderscore}{\kern0pt}entails%
\isanewline%
}%
\SNIP{SIGA-Paper-Statements:thm:sri-ext-entails-1}{%
\isa{{\isasymlbrakk}\isaconst{sri{\isacharunderscore}{\kern0pt}tab}\ \isavar{slt}\ \isavar{sR}\ \isavar{E}\ \isavar{ar}\ \isavar{lv}\ \isavar{ante}{\isacharsemicolon}{\kern0pt}\ \isaconst{sri{\isacharunderscore}{\kern0pt}tab}\ \isavar{slt{\isacharprime}{\kern0pt}}\ \isavar{sR{\isacharprime}{\kern0pt}}\ \isavar{E{\isacharprime}{\kern0pt}}\ \isavar{ar{\isacharprime}{\kern0pt}}\ \isavar{lv{\isacharprime}{\kern0pt}}\ \isavar{ante{\isacharprime}{\kern0pt}}{\isacharsemicolon}{\kern0pt}\ \isavar{G}\ {\isasymsubseteq}\ \isavar{E}{\isacharsemicolon}{\kern0pt}\ \isavar{G}\ {\isasymsubseteq}\ \isavar{E{\isacharprime}{\kern0pt}}{\isacharsemicolon}{\kern0pt}\ {\isasymAnd}\isabound{k}{\isachardot}{\kern0pt}\ \isabound{k}\ {\isasymin}\ \isavar{G}\ {\isasymLongrightarrow}\ \isavar{ar{\isacharprime}{\kern0pt}}\ \isabound{k}\ {\isacharequal}{\kern0pt}\ \isavar{ar}\ \isabound{k}{\isacharsemicolon}{\kern0pt}\ {\isasymAnd}\isabound{k}\ \isabound{ts}{\isachardot}{\kern0pt}\ {\isasymlbrakk}\isabound{k}\ {\isasymin}\ \isavar{G}{\isacharsemicolon}{\kern0pt}\ \isaconst{length}\ \isabound{ts}\ {\isacharequal}{\kern0pt}\ \isavar{ar}\ \isabound{k}{\isasymrbrakk}\ {\isasymLongrightarrow}\ \isavar{ante{\isacharprime}{\kern0pt}}\ \isabound{k}\ \isabound{ts}\ {\isacharequal}{\kern0pt}\ \isavar{ante}\ \isabound{k}\ \isabound{ts}{\isacharsemicolon}{\kern0pt}\ {\isasymAnd}\isabound{k}{\isachardot}{\kern0pt}\ \isabound{k}\ {\isasymin}\ \isavar{E}\ {\isasymLongrightarrow}\ \isaconst{sri{\isacharunderscore}{\kern0pt}ok}\ \isavar{E}\ {\isacharparenleft}{\kern0pt}{\isasymlambda}\isabound{j}{\isachardot}{\kern0pt}\ \isabound{j}\ {\isasymin}\ \isavar{G}{\isacharparenright}{\kern0pt}\ {\isacharparenleft}{\kern0pt}\isavar{ante}\ \isabound{k}\ {\isacharparenleft}{\kern0pt}\isaconst{map}\ \isaconst{trmVar}\ {\isacharbrackleft}{\kern0pt}{\isadigit{0}}{\isachardot}{\kern0pt}{\isachardot}{\kern0pt}{\isacharless}{\kern0pt}\isavar{ar}\ \isabound{k}{\isacharbrackright}{\kern0pt}{\isacharparenright}{\kern0pt}{\isacharparenright}{\kern0pt}{\isacharsemicolon}{\kern0pt}\ {\isasymAnd}\isabound{k}{\isachardot}{\kern0pt}\ {\isasymlbrakk}\isabound{k}\ {\isasymin}\ \isavar{E}{\isacharsemicolon}{\kern0pt}\ \isabound{k}\ {\isasymnotin}\ \isavar{G}{\isasymrbrakk}\ {\isasymLongrightarrow}\ \isavar{J}\ \isabound{k}\ {\isasymin}\ \isavar{G}\ {\isasymand}\ \isavar{ar}\ {\isacharparenleft}{\kern0pt}\isavar{J}\ \isabound{k}{\isacharparenright}{\kern0pt}\ {\isacharequal}{\kern0pt}\ \isavar{ar}\ \isabound{k}{\isacharsemicolon}{\kern0pt}\ {\isasymAnd}\isabound{k}\ \isabound{ts}{\isachardot}{\kern0pt}\ {\isasymlbrakk}\isabound{k}\ {\isasymin}\ \isavar{E}{\isacharsemicolon}{\kern0pt}\ \isabound{k}\ {\isasymnotin}\ \isavar{G}{\isacharsemicolon}{\kern0pt}\ \isaconst{length}\ \isabound{ts}\ {\isacharequal}{\kern0pt}\ \isavar{ar}\ \isabound{k}{\isasymrbrakk}\ {\isasymLongrightarrow}\ \isavar{ante}\ {\isacharparenleft}{\kern0pt}\isavar{J}\ \isabound{k}{\isacharparenright}{\kern0pt}\ \isabound{ts}\ {\isacharequal}{\kern0pt}\ \isavar{ante}\ \isabound{k}\ \isabound{ts}{\isacharsemicolon}{\kern0pt}\ \isaconst{prf{\isacharunderscore}{\kern0pt}derives{\isachardot}{\kern0pt}entails}\ {\isacharparenleft}{\kern0pt}\isaconst{sri{\isacharunderscore}{\kern0pt}host{\isachardot}{\kern0pt}sri{\isacharunderscore}{\kern0pt}derives}\ \isavar{E}\ \isavar{ar}\ \isavar{ante}\ {\isacharparenleft}{\kern0pt}\isaconst{sri{\isacharunderscore}{\kern0pt}tab{\isachardot}{\kern0pt}sgf{\isacharunderscore}{\kern0pt}gfix}\ \isavar{E}\ \isavar{ar}{\isacharparenright}{\kern0pt}\ {\isacharparenleft}{\kern0pt}{\isasymlambda}{\isacharunderscore}{\kern0pt}\ {\isacharunderscore}{\kern0pt}{\isachardot}{\kern0pt}\ {\isacharbrackleft}{\kern0pt}{\isacharbrackright}{\kern0pt}{\isacharparenright}{\kern0pt}{\isacharparenright}{\kern0pt}\ \isavar{{\isasymGamma}}\ \isavar{c}{\isasymrbrakk}\ {\isasymLongrightarrow}\ \isaconst{prf{\isacharunderscore}{\kern0pt}derives{\isachardot}{\kern0pt}entails}\ {\isacharparenleft}{\kern0pt}\isaconst{sri{\isacharunderscore}{\kern0pt}host{\isachardot}{\kern0pt}sri{\isacharunderscore}{\kern0pt}derives}\ \isavar{E{\isacharprime}{\kern0pt}}\ \isavar{ar{\isacharprime}{\kern0pt}}\ \isavar{ante{\isacharprime}{\kern0pt}}\ {\isacharparenleft}{\kern0pt}\isaconst{sri{\isacharunderscore}{\kern0pt}tab{\isachardot}{\kern0pt}sgf{\isacharunderscore}{\kern0pt}gfix}\ \isavar{E{\isacharprime}{\kern0pt}}\ \isavar{ar{\isacharprime}{\kern0pt}}{\isacharparenright}{\kern0pt}\ {\isacharparenleft}{\kern0pt}{\isasymlambda}{\isacharunderscore}{\kern0pt}\ {\isacharunderscore}{\kern0pt}{\isachardot}{\kern0pt}\ {\isacharbrackleft}{\kern0pt}{\isacharbrackright}{\kern0pt}{\isacharparenright}{\kern0pt}{\isacharparenright}{\kern0pt}\ {\isacharparenleft}{\kern0pt}\isaconst{rku{\isacharunderscore}{\kern0pt}ren}\ {\isacharparenleft}{\kern0pt}\isaconst{sri{\isacharunderscore}{\kern0pt}tw}\ \isavar{E}\ \isavar{G}\ \isavar{J}{\isacharparenright}{\kern0pt}\ {\isacharbar}{\kern0pt}{\isacharbackquote}{\kern0pt}{\isacharbar}{\kern0pt}\ \isavar{{\isasymGamma}}{\isacharparenright}{\kern0pt}\ {\isacharparenleft}{\kern0pt}\isaconst{rku{\isacharunderscore}{\kern0pt}ren}\ {\isacharparenleft}{\kern0pt}\isaconst{sri{\isacharunderscore}{\kern0pt}tw}\ \isavar{E}\ \isavar{G}\ \isavar{J}{\isacharparenright}{\kern0pt}\ \isavar{c}{\isacharparenright}{\kern0pt}\isasep\isanewline
}%
\SNIP{SIGA-Paper-Statements:thm:sri-ext-entails-2}{%
{\isasymlbrakk}\isaconst{sri{\isacharunderscore}{\kern0pt}tab}\ \isavar{slt}\ \isavar{sR}\ \isavar{E}\ \isavar{ar}\ \isavar{lv}\ \isavar{ante}{\isacharsemicolon}{\kern0pt}\ \isaconst{sri{\isacharunderscore}{\kern0pt}tab}\ \isavar{slt{\isacharprime}{\kern0pt}}\ \isavar{sR{\isacharprime}{\kern0pt}}\ \isavar{E{\isacharprime}{\kern0pt}}\ \isavar{ar{\isacharprime}{\kern0pt}}\ \isavar{lv{\isacharprime}{\kern0pt}}\ \isavar{ante{\isacharprime}{\kern0pt}}{\isacharsemicolon}{\kern0pt}\ \isavar{G}\ {\isasymsubseteq}\ \isavar{E}{\isacharsemicolon}{\kern0pt}\ \isavar{G}\ {\isasymsubseteq}\ \isavar{E{\isacharprime}{\kern0pt}}{\isacharsemicolon}{\kern0pt}\ {\isasymAnd}\isabound{k}{\isachardot}{\kern0pt}\ \isabound{k}\ {\isasymin}\ \isavar{G}\ {\isasymLongrightarrow}\ \isavar{ar{\isacharprime}{\kern0pt}}\ \isabound{k}\ {\isacharequal}{\kern0pt}\ \isavar{ar}\ \isabound{k}{\isacharsemicolon}{\kern0pt}\ {\isasymAnd}\isabound{k}\ \isabound{ts}{\isachardot}{\kern0pt}\ {\isasymlbrakk}\isabound{k}\ {\isasymin}\ \isavar{G}{\isacharsemicolon}{\kern0pt}\ \isaconst{length}\ \isabound{ts}\ {\isacharequal}{\kern0pt}\ \isavar{ar}\ \isabound{k}{\isasymrbrakk}\ {\isasymLongrightarrow}\ \isavar{ante{\isacharprime}{\kern0pt}}\ \isabound{k}\ \isabound{ts}\ {\isacharequal}{\kern0pt}\ \isavar{ante}\ \isabound{k}\ \isabound{ts}{\isacharsemicolon}{\kern0pt}\ {\isasymAnd}\isabound{k}{\isachardot}{\kern0pt}\ \isabound{k}\ {\isasymin}\ \isavar{E}\ {\isasymLongrightarrow}\ \isaconst{sri{\isacharunderscore}{\kern0pt}ok}\ \isavar{E}\ {\isacharparenleft}{\kern0pt}{\isasymlambda}\isabound{j}{\isachardot}{\kern0pt}\ \isabound{j}\ {\isasymin}\ \isavar{G}{\isacharparenright}{\kern0pt}\ {\isacharparenleft}{\kern0pt}\isavar{ante}\ \isabound{k}\ {\isacharparenleft}{\kern0pt}\isaconst{map}\ \isaconst{trmVar}\ {\isacharbrackleft}{\kern0pt}{\isadigit{0}}{\isachardot}{\kern0pt}{\isachardot}{\kern0pt}{\isacharless}{\kern0pt}\isavar{ar}\ \isabound{k}{\isacharbrackright}{\kern0pt}{\isacharparenright}{\kern0pt}{\isacharparenright}{\kern0pt}{\isacharsemicolon}{\kern0pt}\ {\isasymAnd}\isabound{k}{\isachardot}{\kern0pt}\ {\isasymlbrakk}\isabound{k}\ {\isasymin}\ \isavar{E}{\isacharsemicolon}{\kern0pt}\ \isabound{k}\ {\isasymnotin}\ \isavar{G}{\isasymrbrakk}\ {\isasymLongrightarrow}\ \isavar{J}\ \isabound{k}\ {\isasymin}\ \isavar{G}\ {\isasymand}\ \isavar{ar}\ {\isacharparenleft}{\kern0pt}\isavar{J}\ \isabound{k}{\isacharparenright}{\kern0pt}\ {\isacharequal}{\kern0pt}\ \isavar{ar}\ \isabound{k}{\isacharsemicolon}{\kern0pt}\ {\isasymAnd}\isabound{k}\ \isabound{ts}{\isachardot}{\kern0pt}\ {\isasymlbrakk}\isabound{k}\ {\isasymin}\ \isavar{E}{\isacharsemicolon}{\kern0pt}\ \isabound{k}\ {\isasymnotin}\ \isavar{G}{\isacharsemicolon}{\kern0pt}\ \isaconst{length}\ \isabound{ts}\ {\isacharequal}{\kern0pt}\ \isavar{ar}\ \isabound{k}{\isasymrbrakk}\ {\isasymLongrightarrow}\ \isavar{ante}\ {\isacharparenleft}{\kern0pt}\isavar{J}\ \isabound{k}{\isacharparenright}{\kern0pt}\ \isabound{ts}\ {\isacharequal}{\kern0pt}\ \isavar{ante}\ \isabound{k}\ \isabound{ts}{\isacharsemicolon}{\kern0pt}\ \isaconst{prf{\isacharunderscore}{\kern0pt}derives{\isachardot}{\kern0pt}entails}\ {\isacharparenleft}{\kern0pt}\isaconst{sri{\isacharunderscore}{\kern0pt}host{\isachardot}{\kern0pt}sri{\isacharunderscore}{\kern0pt}derives}\ \isavar{E}\ \isavar{ar}\ \isavar{ante}\ {\isacharparenleft}{\kern0pt}\isaconst{sri{\isacharunderscore}{\kern0pt}tab{\isachardot}{\kern0pt}sgf{\isacharunderscore}{\kern0pt}gfix}\ \isavar{E}\ \isavar{ar}{\isacharparenright}{\kern0pt}\ {\isacharparenleft}{\kern0pt}{\isasymlambda}{\isacharunderscore}{\kern0pt}\ {\isacharunderscore}{\kern0pt}{\isachardot}{\kern0pt}\ {\isacharbrackleft}{\kern0pt}{\isacharbrackright}{\kern0pt}{\isacharparenright}{\kern0pt}{\isacharparenright}{\kern0pt}\ \isavar{{\isasymGamma}}\ \isavar{c}{\isacharsemicolon}{\kern0pt}\ {\isasymforall}\isabound{t}{\isacharbar}{\kern0pt}{\isasymin}{\isacharbar}{\kern0pt}\isavar{{\isasymGamma}}{\isachardot}{\kern0pt}\ \isaconst{sri{\isacharunderscore}{\kern0pt}ok}\ \isavar{E}\ {\isacharparenleft}{\kern0pt}{\isasymlambda}\isabound{j}{\isachardot}{\kern0pt}\ \isabound{j}\ {\isasymin}\ \isavar{G}{\isacharparenright}{\kern0pt}\ \isabound{t}{\isacharsemicolon}{\kern0pt}\ \isaconst{sri{\isacharunderscore}{\kern0pt}ok}\ \isavar{E}\ {\isacharparenleft}{\kern0pt}{\isasymlambda}\isabound{j}{\isachardot}{\kern0pt}\ \isabound{j}\ {\isasymin}\ \isavar{G}{\isacharparenright}{\kern0pt}\ \isavar{c}{\isasymrbrakk}\ {\isasymLongrightarrow}\ \isaconst{prf{\isacharunderscore}{\kern0pt}derives{\isachardot}{\kern0pt}entails}\ {\isacharparenleft}{\kern0pt}\isaconst{sri{\isacharunderscore}{\kern0pt}host{\isachardot}{\kern0pt}sri{\isacharunderscore}{\kern0pt}derives}\ \isavar{E{\isacharprime}{\kern0pt}}\ \isavar{ar{\isacharprime}{\kern0pt}}\ \isavar{ante{\isacharprime}{\kern0pt}}\ {\isacharparenleft}{\kern0pt}\isaconst{sri{\isacharunderscore}{\kern0pt}tab{\isachardot}{\kern0pt}sgf{\isacharunderscore}{\kern0pt}gfix}\ \isavar{E{\isacharprime}{\kern0pt}}\ \isavar{ar{\isacharprime}{\kern0pt}}{\isacharparenright}{\kern0pt}\ {\isacharparenleft}{\kern0pt}{\isasymlambda}{\isacharunderscore}{\kern0pt}\ {\isacharunderscore}{\kern0pt}{\isachardot}{\kern0pt}\ {\isacharbrackleft}{\kern0pt}{\isacharbrackright}{\kern0pt}{\isacharparenright}{\kern0pt}{\isacharparenright}{\kern0pt}\ \isavar{{\isasymGamma}}\ \isavar{c}}%
}%
\SNIP{SIGA-Paper-Statements:thm:sri-ext-mor-0}{%
\isakeywordONE{thm}\isamarkupfalse%
\ sri{\isacharunderscore}{\kern0pt}ext{\isacharunderscore}{\kern0pt}mor%
\isanewline%
}%
\SNIP{SIGA-Paper-Statements:thm:sri-ext-mor-1}{%
\isa{{\isasymlbrakk}\isaconst{sri{\isacharunderscore}{\kern0pt}tab}\ \isavar{slt}\ \isavar{sR}\ \isavar{E}\ \isavar{ar}\ \isavar{lv}\ \isavar{ante}{\isacharsemicolon}{\kern0pt}\ \isaconst{sri{\isacharunderscore}{\kern0pt}tab}\ \isavar{slt{\isacharprime}{\kern0pt}}\ \isavar{sR{\isacharprime}{\kern0pt}}\ \isavar{E{\isacharprime}{\kern0pt}}\ \isavar{ar{\isacharprime}{\kern0pt}}\ \isavar{lv{\isacharprime}{\kern0pt}}\ \isavar{ante{\isacharprime}{\kern0pt}}{\isacharsemicolon}{\kern0pt}\ \isavar{G}\ {\isasymsubseteq}\ \isavar{E}{\isacharsemicolon}{\kern0pt}\ \isavar{G}\ {\isasymsubseteq}\ \isavar{E{\isacharprime}{\kern0pt}}{\isacharsemicolon}{\kern0pt}\ {\isasymAnd}\isabound{k}{\isachardot}{\kern0pt}\ \isabound{k}\ {\isasymin}\ \isavar{G}\ {\isasymLongrightarrow}\ \isavar{ar{\isacharprime}{\kern0pt}}\ \isabound{k}\ {\isacharequal}{\kern0pt}\ \isavar{ar}\ \isabound{k}{\isacharsemicolon}{\kern0pt}\ {\isasymAnd}\isabound{k}\ \isabound{ts}{\isachardot}{\kern0pt}\ {\isasymlbrakk}\isabound{k}\ {\isasymin}\ \isavar{G}{\isacharsemicolon}{\kern0pt}\ \isaconst{length}\ \isabound{ts}\ {\isacharequal}{\kern0pt}\ \isavar{ar}\ \isabound{k}{\isasymrbrakk}\ {\isasymLongrightarrow}\ \isavar{ante{\isacharprime}{\kern0pt}}\ \isabound{k}\ \isabound{ts}\ {\isacharequal}{\kern0pt}\ \isavar{ante}\ \isabound{k}\ \isabound{ts}{\isacharsemicolon}{\kern0pt}\ {\isasymAnd}\isabound{k}{\isachardot}{\kern0pt}\ \isabound{k}\ {\isasymin}\ \isavar{E}\ {\isasymLongrightarrow}\ \isaconst{sri{\isacharunderscore}{\kern0pt}ok}\ \isavar{E}\ {\isacharparenleft}{\kern0pt}{\isasymlambda}\isabound{j}{\isachardot}{\kern0pt}\ \isabound{j}\ {\isasymin}\ \isavar{G}{\isacharparenright}{\kern0pt}\ {\isacharparenleft}{\kern0pt}\isavar{ante}\ \isabound{k}\ {\isacharparenleft}{\kern0pt}\isaconst{map}\ \isaconst{trmVar}\ {\isacharbrackleft}{\kern0pt}{\isadigit{0}}{\isachardot}{\kern0pt}{\isachardot}{\kern0pt}{\isacharless}{\kern0pt}\isavar{ar}\ \isabound{k}{\isacharbrackright}{\kern0pt}{\isacharparenright}{\kern0pt}{\isacharparenright}{\kern0pt}{\isacharsemicolon}{\kern0pt}\ {\isasymAnd}\isabound{k}{\isachardot}{\kern0pt}\ {\isasymlbrakk}\isabound{k}\ {\isasymin}\ \isavar{E}{\isacharsemicolon}{\kern0pt}\ \isabound{k}\ {\isasymnotin}\ \isavar{G}{\isasymrbrakk}\ {\isasymLongrightarrow}\ \isavar{J}\ \isabound{k}\ {\isasymin}\ \isavar{G}\ {\isasymand}\ \isavar{ar}\ {\isacharparenleft}{\kern0pt}\isavar{J}\ \isabound{k}{\isacharparenright}{\kern0pt}\ {\isacharequal}{\kern0pt}\ \isavar{ar}\ \isabound{k}{\isacharsemicolon}{\kern0pt}\ {\isasymAnd}\isabound{k}\ \isabound{ts}{\isachardot}{\kern0pt}\ {\isasymlbrakk}\isabound{k}\ {\isasymin}\ \isavar{E}{\isacharsemicolon}{\kern0pt}\ \isabound{k}\ {\isasymnotin}\ \isavar{G}{\isacharsemicolon}{\kern0pt}\ \isaconst{length}\ \isabound{ts}\ {\isacharequal}{\kern0pt}\ \isavar{ar}\ \isabound{k}{\isasymrbrakk}\ {\isasymLongrightarrow}\ \isavar{ante}\ {\isacharparenleft}{\kern0pt}\isavar{J}\ \isabound{k}{\isacharparenright}{\kern0pt}\ \isabound{ts}\ {\isacharequal}{\kern0pt}\ \isavar{ante}\ \isabound{k}\ \isabound{ts}{\isasymrbrakk}\ {\isasymLongrightarrow}\ \isaconst{sri{\isacharunderscore}{\kern0pt}mor}\ \isavar{slt}\ \isavar{sR}\ \isavar{E}\ \isavar{ar}\ \isavar{lv}\ \isavar{ante}\ \isavar{slt{\isacharprime}{\kern0pt}}\ \isavar{sR{\isacharprime}{\kern0pt}}\ \isavar{E{\isacharprime}{\kern0pt}}\ \isavar{ar{\isacharprime}{\kern0pt}}\ \isavar{lv{\isacharprime}{\kern0pt}}\ \isavar{ante{\isacharprime}{\kern0pt}}\ {\isacharparenleft}{\kern0pt}\isaconst{sri{\isacharunderscore}{\kern0pt}tw}\ \isavar{E}\ \isavar{G}\ \isavar{J}{\isacharparenright}{\kern0pt}}%
}%
\SNIP{SIGA-Paper-Statements:thm:sc-ante-closed-0}{%
\isakeywordONE{thm}\isamarkupfalse%
\ sc{\isacharunderscore}{\kern0pt}ante{\isacharunderscore}{\kern0pt}closed%
\isanewline%
}%
\SNIP{SIGA-Paper-Statements:thm:sc-ante-closed-1}{%
\isa{{\isasymlbrakk}\isaconst{sri{\isacharunderscore}{\kern0pt}ord}\ \isavar{sR}{\isacharsemicolon}{\kern0pt}\ \isavar{k}\ {\isasymin}\ \isaconst{sc{\isacharunderscore}{\kern0pt}E}{\isacharsemicolon}{\kern0pt}\ {\isasymforall}\isabound{u}{\isasymin}\isaconst{set}\ \isavar{ts}{\isachardot}{\kern0pt}\ \isaconst{sri{\isacharunderscore}{\kern0pt}ok}\ \isaconst{sc{\isacharunderscore}{\kern0pt}E}\ {\isacharparenleft}{\kern0pt}{\isasymlambda}\isabound{j}{\isachardot}{\kern0pt}\ \isabound{j}\ {\isasymin}\ \isaconst{sc{\isacharunderscore}{\kern0pt}G}\ \isavar{A}{\isacharparenright}{\kern0pt}\ \isabound{u}{\isasymrbrakk}\ {\isasymLongrightarrow}\ \isaconst{sri{\isacharunderscore}{\kern0pt}ok}\ \isaconst{sc{\isacharunderscore}{\kern0pt}E}\ {\isacharparenleft}{\kern0pt}{\isasymlambda}\isabound{j}{\isachardot}{\kern0pt}\ \isabound{j}\ {\isasymin}\ \isaconst{sc{\isacharunderscore}{\kern0pt}G}\ \isavar{A}{\isacharparenright}{\kern0pt}\ {\isacharparenleft}{\kern0pt}\isaconst{sc{\isacharunderscore}{\kern0pt}ante}\ \isavar{A}\ \isavar{sR}\ \isavar{k}\ \isavar{ts}{\isacharparenright}{\kern0pt}}%
}%
\SNIP{SIGA-Paper-Statements:thm:sc-u-mor-0}{%
\isakeywordONE{thm}\isamarkupfalse%
\ sc{\isacharunderscore}{\kern0pt}u{\isacharunderscore}{\kern0pt}mor%
\isanewline%
}%
\SNIP{SIGA-Paper-Statements:thm:sc-u-mor-1}{%
\isa{{\isasymlbrakk}\isaconst{sri{\isacharunderscore}{\kern0pt}ord}\ \isavar{sR}{\isacharsemicolon}{\kern0pt}\ \isaconst{sri{\isacharunderscore}{\kern0pt}ord}\ \isavar{sR{\isacharprime}{\kern0pt}}{\isasymrbrakk}\ {\isasymLongrightarrow}\ \isaconst{sri{\isacharunderscore}{\kern0pt}mor}\ \isavar{slt}\ \isavar{sR}\ \isaconst{rku{\isacharunderscore}{\kern0pt}E}\ \isaconst{rku{\isacharunderscore}{\kern0pt}ar}\ \isaconst{rku{\isacharunderscore}{\kern0pt}lv}\ \isaconst{rku{\isacharunderscore}{\kern0pt}ante}\ \isavar{slt{\isacharprime}{\kern0pt}}\ \isavar{sR{\isacharprime}{\kern0pt}}\ \isaconst{sc{\isacharunderscore}{\kern0pt}E}\ \isaconst{sc{\isacharunderscore}{\kern0pt}ar}\ \isaconst{sc{\isacharunderscore}{\kern0pt}rk}\ {\isacharparenleft}{\kern0pt}\isaconst{sc{\isacharunderscore}{\kern0pt}ante}\ \isavar{A}\ \isavar{sR{\isacharprime}{\kern0pt}}{\isacharparenright}{\kern0pt}\ \isaconst{sc{\isacharunderscore}{\kern0pt}u}}%
}%
\SNIP{SIGA-Paper-Statements:thm:sc-contains-univ-wft-0}{%
\isakeywordONE{thm}\isamarkupfalse%
\ sc{\isacharunderscore}{\kern0pt}contains{\isacharunderscore}{\kern0pt}univ{\isacharunderscore}{\kern0pt}wft%
\isanewline%
}%
\SNIP{SIGA-Paper-Statements:thm:sc-contains-univ-wft-1}{%
\isa{{\isasymlbrakk}\isaconst{sri{\isacharunderscore}{\kern0pt}ord}\ \isavar{sR}{\isacharsemicolon}{\kern0pt}\ \isaconst{prf{\isacharunderscore}{\kern0pt}derives{\isachardot}{\kern0pt}entails}\ {\isacharparenleft}{\kern0pt}\isaconst{sri{\isacharunderscore}{\kern0pt}host{\isachardot}{\kern0pt}sri{\isacharunderscore}{\kern0pt}derives}\ \isaconst{rku{\isacharunderscore}{\kern0pt}E}\ \isaconst{rku{\isacharunderscore}{\kern0pt}ar}\ \isaconst{rku{\isacharunderscore}{\kern0pt}ante}\ {\isacharparenleft}{\kern0pt}\isaconst{sri{\isacharunderscore}{\kern0pt}tab{\isachardot}{\kern0pt}sgf{\isacharunderscore}{\kern0pt}gfix}\ \isaconst{rku{\isacharunderscore}{\kern0pt}E}\ \isaconst{rku{\isacharunderscore}{\kern0pt}ar}{\isacharparenright}{\kern0pt}\ {\isacharparenleft}{\kern0pt}{\isasymlambda}{\isacharunderscore}{\kern0pt}\ {\isacharunderscore}{\kern0pt}{\isachardot}{\kern0pt}\ {\isacharbrackleft}{\kern0pt}{\isacharbrackright}{\kern0pt}{\isacharparenright}{\kern0pt}{\isacharparenright}{\kern0pt}\ {\isasymemptyset}\ \isavar{c}{\isacharsemicolon}{\kern0pt}\ \isaconst{wft}\ \isavar{c}{\isasymrbrakk}\ {\isasymLongrightarrow}\ \isaconst{prf{\isacharunderscore}{\kern0pt}derives{\isachardot}{\kern0pt}entails}\ {\isacharparenleft}{\kern0pt}\isaconst{sri{\isacharunderscore}{\kern0pt}host{\isachardot}{\kern0pt}sri{\isacharunderscore}{\kern0pt}derives}\ \isaconst{sc{\isacharunderscore}{\kern0pt}E}\ \isaconst{sc{\isacharunderscore}{\kern0pt}ar}\ {\isacharparenleft}{\kern0pt}\isaconst{sc{\isacharunderscore}{\kern0pt}ante}\ \isavar{A}\ \isavar{sR}{\isacharparenright}{\kern0pt}\ {\isacharparenleft}{\kern0pt}\isaconst{sri{\isacharunderscore}{\kern0pt}tab{\isachardot}{\kern0pt}sgf{\isacharunderscore}{\kern0pt}gfix}\ \isaconst{sc{\isacharunderscore}{\kern0pt}E}\ \isaconst{sc{\isacharunderscore}{\kern0pt}ar}{\isacharparenright}{\kern0pt}\ {\isacharparenleft}{\kern0pt}{\isasymlambda}{\isacharunderscore}{\kern0pt}\ {\isacharunderscore}{\kern0pt}{\isachardot}{\kern0pt}\ {\isacharbrackleft}{\kern0pt}{\isacharbrackright}{\kern0pt}{\isacharparenright}{\kern0pt}{\isacharparenright}{\kern0pt}\ {\isasymemptyset}\ \isavar{c}}%
}%
\SNIP{SIGA-Paper-Statements:thm:sc-assign-ext-wft-0}{%
\isakeywordONE{thm}\isamarkupfalse%
\ sc{\isacharunderscore}{\kern0pt}assign{\isacharunderscore}{\kern0pt}ext{\isacharunderscore}{\kern0pt}wft%
\isanewline%
}%
\SNIP{SIGA-Paper-Statements:thm:sc-assign-ext-wft-1}{%
\isa{{\isasymlbrakk}\isaconst{sri{\isacharunderscore}{\kern0pt}ord}\ \isavar{sR}{\isacharsemicolon}{\kern0pt}\ \isaconst{sri{\isacharunderscore}{\kern0pt}ord}\ \isavar{sR{\isacharprime}{\kern0pt}}{\isacharsemicolon}{\kern0pt}\ \isavar{A}\ {\isasymsubseteq}\ \isavar{A{\isacharprime}{\kern0pt}}{\isacharsemicolon}{\kern0pt}\ {\isasymAnd}\isabound{r}{\isachardot}{\kern0pt}\ \isaconst{sc{\isacharunderscore}{\kern0pt}pid}\ \isabound{r}\ {\isasymin}\ \isavar{A}\ {\isasymLongrightarrow}\ \isavar{sR{\isacharprime}{\kern0pt}}\ \isabound{r}\ {\isacharequal}{\kern0pt}\ \isavar{sR}\ \isabound{r}{\isacharsemicolon}{\kern0pt}\ \isaconst{prf{\isacharunderscore}{\kern0pt}derives{\isachardot}{\kern0pt}entails}\ {\isacharparenleft}{\kern0pt}\isaconst{sri{\isacharunderscore}{\kern0pt}host{\isachardot}{\kern0pt}sri{\isacharunderscore}{\kern0pt}derives}\ \isaconst{sc{\isacharunderscore}{\kern0pt}E}\ \isaconst{sc{\isacharunderscore}{\kern0pt}ar}\ {\isacharparenleft}{\kern0pt}\isaconst{sc{\isacharunderscore}{\kern0pt}ante}\ \isavar{A}\ \isavar{sR}{\isacharparenright}{\kern0pt}\ {\isacharparenleft}{\kern0pt}\isaconst{sri{\isacharunderscore}{\kern0pt}tab{\isachardot}{\kern0pt}sgf{\isacharunderscore}{\kern0pt}gfix}\ \isaconst{sc{\isacharunderscore}{\kern0pt}E}\ \isaconst{sc{\isacharunderscore}{\kern0pt}ar}{\isacharparenright}{\kern0pt}\ {\isacharparenleft}{\kern0pt}{\isasymlambda}{\isacharunderscore}{\kern0pt}\ {\isacharunderscore}{\kern0pt}{\isachardot}{\kern0pt}\ {\isacharbrackleft}{\kern0pt}{\isacharbrackright}{\kern0pt}{\isacharparenright}{\kern0pt}{\isacharparenright}{\kern0pt}\ {\isasymemptyset}\ \isavar{c}{\isacharsemicolon}{\kern0pt}\ \isaconst{wft}\ \isavar{c}{\isasymrbrakk}\ {\isasymLongrightarrow}\ \isaconst{prf{\isacharunderscore}{\kern0pt}derives{\isachardot}{\kern0pt}entails}\ {\isacharparenleft}{\kern0pt}\isaconst{sri{\isacharunderscore}{\kern0pt}host{\isachardot}{\kern0pt}sri{\isacharunderscore}{\kern0pt}derives}\ \isaconst{sc{\isacharunderscore}{\kern0pt}E}\ \isaconst{sc{\isacharunderscore}{\kern0pt}ar}\ {\isacharparenleft}{\kern0pt}\isaconst{sc{\isacharunderscore}{\kern0pt}ante}\ \isavar{A{\isacharprime}{\kern0pt}}\ \isavar{sR{\isacharprime}{\kern0pt}}{\isacharparenright}{\kern0pt}\ {\isacharparenleft}{\kern0pt}\isaconst{sri{\isacharunderscore}{\kern0pt}tab{\isachardot}{\kern0pt}sgf{\isacharunderscore}{\kern0pt}gfix}\ \isaconst{sc{\isacharunderscore}{\kern0pt}E}\ \isaconst{sc{\isacharunderscore}{\kern0pt}ar}{\isacharparenright}{\kern0pt}\ {\isacharparenleft}{\kern0pt}{\isasymlambda}{\isacharunderscore}{\kern0pt}\ {\isacharunderscore}{\kern0pt}{\isachardot}{\kern0pt}\ {\isacharbrackleft}{\kern0pt}{\isacharbrackright}{\kern0pt}{\isacharparenright}{\kern0pt}{\isacharparenright}{\kern0pt}\ {\isasymemptyset}\ \isavar{c}}%
}%
\SNIP{SIGA-Paper-Statements:thm:sc-assign-id-0}{%
\isakeywordONE{thm}\isamarkupfalse%
\ sc{\isacharunderscore}{\kern0pt}assign{\isacharunderscore}{\kern0pt}id%
\isanewline%
}%
\SNIP{SIGA-Paper-Statements:thm:sc-assign-id-1}{%
\isa{{\isasymlbrakk}\isaconst{sri{\isacharunderscore}{\kern0pt}ord}\ \isavar{sR}{\isacharsemicolon}{\kern0pt}\ \isaconst{sri{\isacharunderscore}{\kern0pt}ord}\ \isavar{Ri}{\isacharsemicolon}{\kern0pt}\ \isavar{i}\ {\isasymnotin}\ \isavar{A}{\isacharsemicolon}{\kern0pt}\ \isaconst{prf{\isacharunderscore}{\kern0pt}derives{\isachardot}{\kern0pt}entails}\ {\isacharparenleft}{\kern0pt}\isaconst{sri{\isacharunderscore}{\kern0pt}host{\isachardot}{\kern0pt}sri{\isacharunderscore}{\kern0pt}derives}\ \isaconst{sc{\isacharunderscore}{\kern0pt}E}\ \isaconst{sc{\isacharunderscore}{\kern0pt}ar}\ {\isacharparenleft}{\kern0pt}\isaconst{sc{\isacharunderscore}{\kern0pt}ante}\ \isavar{A}\ \isavar{sR}{\isacharparenright}{\kern0pt}\ {\isacharparenleft}{\kern0pt}\isaconst{sri{\isacharunderscore}{\kern0pt}tab{\isachardot}{\kern0pt}sgf{\isacharunderscore}{\kern0pt}gfix}\ \isaconst{sc{\isacharunderscore}{\kern0pt}E}\ \isaconst{sc{\isacharunderscore}{\kern0pt}ar}{\isacharparenright}{\kern0pt}\ {\isacharparenleft}{\kern0pt}{\isasymlambda}{\isacharunderscore}{\kern0pt}\ {\isacharunderscore}{\kern0pt}{\isachardot}{\kern0pt}\ {\isacharbrackleft}{\kern0pt}{\isacharbrackright}{\kern0pt}{\isacharparenright}{\kern0pt}{\isacharparenright}{\kern0pt}\ \isavar{{\isasymGamma}}\ \isavar{c}{\isasymrbrakk}\ {\isasymLongrightarrow}\ \isaconst{prf{\isacharunderscore}{\kern0pt}derives{\isachardot}{\kern0pt}entails}\ {\isacharparenleft}{\kern0pt}\isaconst{sri{\isacharunderscore}{\kern0pt}host{\isachardot}{\kern0pt}sri{\isacharunderscore}{\kern0pt}derives}\ \isaconst{sc{\isacharunderscore}{\kern0pt}E}\ \isaconst{sc{\isacharunderscore}{\kern0pt}ar}\ {\isacharparenleft}{\kern0pt}\isaconst{sc{\isacharunderscore}{\kern0pt}ante}\ {\isacharparenleft}{\kern0pt}\isaconst{insert}\ \isavar{i}\ \isavar{A}{\isacharparenright}{\kern0pt}\ {\isacharparenleft}{\kern0pt}\isaconst{sri{\isacharunderscore}{\kern0pt}mix}\ {\isacharparenleft}{\kern0pt}{\isasymlambda}\isabound{r}{\isachardot}{\kern0pt}\ \isaconst{sc{\isacharunderscore}{\kern0pt}pid}\ \isabound{r}\ {\isacharequal}{\kern0pt}\ \isavar{i}{\isacharparenright}{\kern0pt}\ \isavar{Ri}\ \isavar{sR}{\isacharparenright}{\kern0pt}{\isacharparenright}{\kern0pt}\ {\isacharparenleft}{\kern0pt}\isaconst{sri{\isacharunderscore}{\kern0pt}tab{\isachardot}{\kern0pt}sgf{\isacharunderscore}{\kern0pt}gfix}\ \isaconst{sc{\isacharunderscore}{\kern0pt}E}\ \isaconst{sc{\isacharunderscore}{\kern0pt}ar}{\isacharparenright}{\kern0pt}\ {\isacharparenleft}{\kern0pt}{\isasymlambda}{\isacharunderscore}{\kern0pt}\ {\isacharunderscore}{\kern0pt}{\isachardot}{\kern0pt}\ {\isacharbrackleft}{\kern0pt}{\isacharbrackright}{\kern0pt}{\isacharparenright}{\kern0pt}{\isacharparenright}{\kern0pt}\ {\isacharparenleft}{\kern0pt}\isaconst{rku{\isacharunderscore}{\kern0pt}ren}\ {\isacharparenleft}{\kern0pt}\isaconst{sri{\isacharunderscore}{\kern0pt}tw}\ \isaconst{sc{\isacharunderscore}{\kern0pt}E}\ {\isacharparenleft}{\kern0pt}\isaconst{sc{\isacharunderscore}{\kern0pt}G}\ \isavar{A}{\isacharparenright}{\kern0pt}\ \isaconst{sc{\isacharunderscore}{\kern0pt}vd}{\isacharparenright}{\kern0pt}\ {\isacharbar}{\kern0pt}{\isacharbackquote}{\kern0pt}{\isacharbar}{\kern0pt}\ \isavar{{\isasymGamma}}{\isacharparenright}{\kern0pt}\ {\isacharparenleft}{\kern0pt}\isaconst{rku{\isacharunderscore}{\kern0pt}ren}\ {\isacharparenleft}{\kern0pt}\isaconst{sri{\isacharunderscore}{\kern0pt}tw}\ \isaconst{sc{\isacharunderscore}{\kern0pt}E}\ {\isacharparenleft}{\kern0pt}\isaconst{sc{\isacharunderscore}{\kern0pt}G}\ \isavar{A}{\isacharparenright}{\kern0pt}\ \isaconst{sc{\isacharunderscore}{\kern0pt}vd}{\isacharparenright}{\kern0pt}\ \isavar{c}{\isacharparenright}{\kern0pt}}%
}%
\SNIP{SIGA-Paper-Statements:thm:sc-mention-lt-0}{%
\isakeywordONE{thm}\isamarkupfalse%
\ sc{\isacharunderscore}{\kern0pt}mention{\isacharunderscore}{\kern0pt}lt%
\isanewline%
}%
\SNIP{SIGA-Paper-Statements:thm:sc-mention-lt-1}{%
\isa{\isaconst{sc{\isacharunderscore}{\kern0pt}form}\ \isavar{A}\ \isavar{k}\ {\isasymLongrightarrow}\ \isaconst{sri{\isacharunderscore}{\kern0pt}ok}\ \isaconst{sc{\isacharunderscore}{\kern0pt}E}\ {\isacharparenleft}{\kern0pt}{\isasymlambda}\isabound{j}{\isachardot}{\kern0pt}\ \isabound{j}\ {\isacharless}{\kern0pt}\ \isavar{k}{\isacharparenright}{\kern0pt}\ {\isacharparenleft}{\kern0pt}\isaconst{sc{\isacharunderscore}{\kern0pt}T}\ \isavar{k}{\isacharparenright}{\kern0pt}}%
}%
\SNIP{SIGA-Paper-Statements:thm:scl-WF-omega-tab-0}{%
\isakeywordONE{thm}\isamarkupfalse%
\ scl{\isacharunderscore}{\kern0pt}WF{\isacharunderscore}{\kern0pt}omega{\isacharunderscore}{\kern0pt}tab%
\isanewline%
}%
\SNIP{SIGA-Paper-Statements:thm:scl-WF-omega-tab-1}{%
\isa{{\isasymlbrakk}\isaconst{sri{\isacharunderscore}{\kern0pt}ord}\ \isavar{sR}{\isacharsemicolon}{\kern0pt}\ \isaconst{sc{\isacharunderscore}{\kern0pt}iN}\ {\isasymin}\ \isavar{A}{\isacharsemicolon}{\kern0pt}\ \isavar{sR}\ \isaconst{scl{\isacharunderscore}{\kern0pt}r{\isadigit{0}}}\ {\isacharequal}{\kern0pt}\ \isaconst{sri{\isacharunderscore}{\kern0pt}ltR}{\isasymrbrakk}\ {\isasymLongrightarrow}\ \isaconst{prf{\isacharunderscore}{\kern0pt}derives{\isachardot}{\kern0pt}entails}\ {\isacharparenleft}{\kern0pt}\isaconst{sri{\isacharunderscore}{\kern0pt}host{\isachardot}{\kern0pt}sri{\isacharunderscore}{\kern0pt}derives}\ \isaconst{sc{\isacharunderscore}{\kern0pt}E}\ \isaconst{sc{\isacharunderscore}{\kern0pt}ar}\ {\isacharparenleft}{\kern0pt}\isaconst{sc{\isacharunderscore}{\kern0pt}ante}\ \isavar{A}\ \isavar{sR}{\isacharparenright}{\kern0pt}\ {\isacharparenleft}{\kern0pt}\isaconst{sri{\isacharunderscore}{\kern0pt}tab{\isachardot}{\kern0pt}sgf{\isacharunderscore}{\kern0pt}gfix}\ \isaconst{sc{\isacharunderscore}{\kern0pt}E}\ \isaconst{sc{\isacharunderscore}{\kern0pt}ar}{\isacharparenright}{\kern0pt}\ {\isacharparenleft}{\kern0pt}{\isasymlambda}{\isacharunderscore}{\kern0pt}\ {\isacharunderscore}{\kern0pt}{\isachardot}{\kern0pt}\ {\isacharbrackleft}{\kern0pt}{\isacharbrackright}{\kern0pt}{\isacharparenright}{\kern0pt}{\isacharparenright}{\kern0pt}\ {\isasymemptyset}\ {\isacharparenleft}{\kern0pt}\isaconst{trmWF}\ \isaconst{trmNatD}\ \isaconst{oOpC}{\isacharparenright}{\kern0pt}}%
}%
\SNIP{SIGA-Paper-Statements:thm:scq-WF-omega-0}{%
\isakeywordONE{thm}\isamarkupfalse%
\ scq{\isacharunderscore}{\kern0pt}WF{\isacharunderscore}{\kern0pt}omega%
\isanewline%
}%
\SNIP{SIGA-Paper-Statements:thm:scq-WF-omega-1}{%
\isa{\isaconst{prf{\isacharunderscore}{\kern0pt}derives{\isachardot}{\kern0pt}entails}\ {\isacharparenleft}{\kern0pt}\isaconst{sri{\isacharunderscore}{\kern0pt}host{\isachardot}{\kern0pt}sri{\isacharunderscore}{\kern0pt}derives}\ \isaconst{sc{\isacharunderscore}{\kern0pt}E}\ \isaconst{sc{\isacharunderscore}{\kern0pt}ar}\ {\isacharparenleft}{\kern0pt}\isaconst{sc{\isacharunderscore}{\kern0pt}ante}\ \isaconst{sc{\isacharunderscore}{\kern0pt}AQ}\ \isaconst{sc{\isacharunderscore}{\kern0pt}RQ}{\isacharparenright}{\kern0pt}\ {\isacharparenleft}{\kern0pt}\isaconst{sri{\isacharunderscore}{\kern0pt}tab{\isachardot}{\kern0pt}sgf{\isacharunderscore}{\kern0pt}gfix}\ \isaconst{sc{\isacharunderscore}{\kern0pt}E}\ \isaconst{sc{\isacharunderscore}{\kern0pt}ar}{\isacharparenright}{\kern0pt}\ {\isacharparenleft}{\kern0pt}{\isasymlambda}{\isacharunderscore}{\kern0pt}\ {\isacharunderscore}{\kern0pt}{\isachardot}{\kern0pt}\ {\isacharbrackleft}{\kern0pt}{\isacharbrackright}{\kern0pt}{\isacharparenright}{\kern0pt}{\isacharparenright}{\kern0pt}\ {\isasymemptyset}\ {\isacharparenleft}{\kern0pt}\isaconst{trmWF}\ \isaconst{trmNatD}\ \isaconst{oOpC}{\isacharparenright}{\kern0pt}}%
}%
\SNIP{SIGA-Paper-Statements:thm:sgu-WF-bh-0}{%
\isakeywordONE{thm}\isamarkupfalse%
\ sgu{\isacharunderscore}{\kern0pt}WF{\isacharunderscore}{\kern0pt}bh%
\isanewline%
}%
\SNIP{SIGA-Paper-Statements:thm:sgu-WF-bh-1}{%
\isa{\isaconst{prf{\isacharunderscore}{\kern0pt}derives{\isachardot}{\kern0pt}entails}\ {\isacharparenleft}{\kern0pt}\isaconst{sri{\isacharunderscore}{\kern0pt}host{\isachardot}{\kern0pt}sri{\isacharunderscore}{\kern0pt}derives}\ \isaconst{rku{\isacharunderscore}{\kern0pt}E}\ \isaconst{rku{\isacharunderscore}{\kern0pt}ar}\ \isaconst{rku{\isacharunderscore}{\kern0pt}ante}\ {\isacharparenleft}{\kern0pt}\isaconst{sri{\isacharunderscore}{\kern0pt}tab{\isachardot}{\kern0pt}sgf{\isacharunderscore}{\kern0pt}gfix}\ \isaconst{rku{\isacharunderscore}{\kern0pt}E}\ \isaconst{rku{\isacharunderscore}{\kern0pt}ar}{\isacharparenright}{\kern0pt}\ {\isacharparenleft}{\kern0pt}{\isasymlambda}{\isacharunderscore}{\kern0pt}\ {\isacharunderscore}{\kern0pt}{\isachardot}{\kern0pt}\ {\isacharbrackleft}{\kern0pt}{\isacharbrackright}{\kern0pt}{\isacharparenright}{\kern0pt}{\isacharparenright}{\kern0pt}\ {\isasymemptyset}\ {\isacharparenleft}{\kern0pt}\isaconst{trmWF}\ \isaconst{trmNatD}\ \isaconst{bOpC}{\isacharparenright}{\kern0pt}}%
}%
\SNIP{SIGA-Paper-Statements:thm:sc-good-iff-0}{%
\isakeywordONE{thm}\isamarkupfalse%
\ sc{\isacharunderscore}{\kern0pt}good{\isacharunderscore}{\kern0pt}iff%
\isanewline%
}%
\SNIP{SIGA-Paper-Statements:thm:sc-good-iff-1}{%
\isa{\isaconst{sc{\isacharunderscore}{\kern0pt}good}\ \isavar{A}\ \isavar{k}\ {\isacharequal}{\kern0pt}\ {\isacharparenleft}{\kern0pt}\isaconst{sc{\isacharunderscore}{\kern0pt}form}\ \isavar{A}\ \isavar{k}\ {\isasymand}\ \isaconst{sri{\isacharunderscore}{\kern0pt}ok}\ \isaconst{sc{\isacharunderscore}{\kern0pt}E}\ {\isacharparenleft}{\kern0pt}{\isasymlambda}\isabound{j}{\isachardot}{\kern0pt}\ \isaconst{sc{\isacharunderscore}{\kern0pt}good}\ \isavar{A}\ \isabound{j}\ {\isasymor}\ \isaconst{sc{\isacharunderscore}{\kern0pt}void}\ \isabound{j}{\isacharparenright}{\kern0pt}\ {\isacharparenleft}{\kern0pt}\isaconst{sc{\isacharunderscore}{\kern0pt}T}\ \isavar{k}{\isacharparenright}{\kern0pt}{\isacharparenright}{\kern0pt}}%
}%
\SNIP{SIGA-Paper-Statements:context:sri-mor-0}{%
\isakeywordONE{context}\isamarkupfalse%
\ sri{\isacharunderscore}{\kern0pt}mor%
}%
\SNIP{SIGA-Paper-Statements:thm:sri-mor-entails-0}{%
\isakeywordONE{thm}\isamarkupfalse%
\ sri{\isacharunderscore}{\kern0pt}mor{\isacharunderscore}{\kern0pt}entails%
\isanewline%
}%
\SNIP{SIGA-Paper-Statements:thm:sri-mor-entails-1}{%
\isa{\isaconst{prf{\isacharunderscore}{\kern0pt}derives{\isachardot}{\kern0pt}entails}\ {\isacharparenleft}{\kern0pt}\isaconst{sri{\isacharunderscore}{\kern0pt}host{\isachardot}{\kern0pt}sri{\isacharunderscore}{\kern0pt}derives}\ \isafree{E}\ \isafree{ar}\ \isafree{ante}\ \isaconst{sgf{\isacharunderscore}{\kern0pt}gfix}\ {\isacharparenleft}{\kern0pt}{\isasymlambda}{\isacharunderscore}{\kern0pt}\ {\isacharunderscore}{\kern0pt}{\isachardot}{\kern0pt}\ {\isacharbrackleft}{\kern0pt}{\isacharbrackright}{\kern0pt}{\isacharparenright}{\kern0pt}{\isacharparenright}{\kern0pt}\ \isavar{{\isasymGamma}}\ \isavar{c}\ {\isasymLongrightarrow}\ \isaconst{prf{\isacharunderscore}{\kern0pt}derives{\isachardot}{\kern0pt}entails}\ {\isacharparenleft}{\kern0pt}\isaconst{sri{\isacharunderscore}{\kern0pt}host{\isachardot}{\kern0pt}sri{\isacharunderscore}{\kern0pt}derives}\ \isafree{E{\isacharprime}{\kern0pt}}\ \isafree{ar{\isacharprime}{\kern0pt}}\ \isafree{ante{\isacharprime}{\kern0pt}}\ \isaconst{B{\isachardot}{\kern0pt}sgf{\isacharunderscore}{\kern0pt}gfix}\ {\isacharparenleft}{\kern0pt}{\isasymlambda}{\isacharunderscore}{\kern0pt}\ {\isacharunderscore}{\kern0pt}{\isachardot}{\kern0pt}\ {\isacharbrackleft}{\kern0pt}{\isacharbrackright}{\kern0pt}{\isacharparenright}{\kern0pt}{\isacharparenright}{\kern0pt}\ {\isacharparenleft}{\kern0pt}\isaconst{scm{\isacharunderscore}{\kern0pt}rn}\ {\isacharbar}{\kern0pt}{\isacharbackquote}{\kern0pt}{\isacharbar}{\kern0pt}\ \isavar{{\isasymGamma}}{\isacharparenright}{\kern0pt}\ {\isacharparenleft}{\kern0pt}\isaconst{scm{\isacharunderscore}{\kern0pt}rn}\ \isavar{c}{\isacharparenright}{\kern0pt}}%
}%
\SNIP{SIGA-Paper-Statements:context:sgq-lkf-0}{%
\isakeywordONE{context}\isamarkupfalse%
\ sgq{\isacharunderscore}{\kern0pt}lkf%
}%
\SNIP{SIGA-Paper-Statements:thm:sgq-acc-all-lk-0}{%
\isakeywordONE{thm}\isamarkupfalse%
\ sgq{\isacharunderscore}{\kern0pt}acc{\isacharunderscore}{\kern0pt}all{\isacharunderscore}{\kern0pt}lk%
\isanewline%
}%
\SNIP{SIGA-Paper-Statements:thm:sgq-acc-all-lk-1}{%
\isa{{\isasymemptyset}\ {\isasymturnstile}\ \isactrlbold A\ \isactrlbold {\isasymcdot}\ {\isacharparenleft}{\kern0pt}\isactrlbold {\isasymlambda}\isaconst{sri{\isacharunderscore}{\kern0pt}acc}\ {\isacharparenleft}{\kern0pt}\isaconst{pkR}\ {\isacharparenleft}{\kern0pt}\isaconst{pjLtIdx}\ \isaconst{otqVIdx}\ \isaconst{otq{\isadigit{3}}Idx}{\isacharparenright}{\kern0pt}{\isacharparenright}{\kern0pt}\ \isactrlbold {\isasymcdot}\ \isactrlbold v\isactrlsub {\isadigit{0}}{\isacharparenright}{\kern0pt}}%
}%
\SNIP{SIGA-Paper-Statements:context:scl-ex-0}{%
\isakeywordONE{context}\isamarkupfalse%
\ scl{\isacharunderscore}{\kern0pt}ex%
}%
\SNIP{SIGA-Paper-Statements:thm:scl-ex-sgl-ex-0}{%
\isakeywordONE{thm}\isamarkupfalse%
\ scl{\isacharunderscore}{\kern0pt}ex{\isacharunderscore}{\kern0pt}sgl{\isacharunderscore}{\kern0pt}ex%
\isanewline%
}%
\SNIP{SIGA-Paper-Statements:thm:scl-ex-sgl-ex-1}{%
\isa{\isaconst{sgl{\isacharunderscore}{\kern0pt}ex}\ \isafree{slt}\ \isafree{sR}\ \isafree{E}\ \isafree{ar}\ \isafree{lv}\ \isafree{ante}\ \isafree{K}\ \isafree{KP}}%
}%
\SNIP{SIGA-Paper-Statements:context:scl-fin-0}{%
\isakeywordONE{context}\isamarkupfalse%
\ scl{\isacharunderscore}{\kern0pt}fin%
}%
\SNIP{SIGA-Paper-Statements:thm:scl-fin-sgl-fin-0}{%
\isakeywordONE{thm}\isamarkupfalse%
\ scl{\isacharunderscore}{\kern0pt}fin{\isacharunderscore}{\kern0pt}sgl{\isacharunderscore}{\kern0pt}fin%
\isanewline%
}%
\SNIP{SIGA-Paper-Statements:thm:scl-fin-sgl-fin-1}{%
\isa{\isaconst{sgl{\isacharunderscore}{\kern0pt}fin}\ \isafree{slt}\ \isafree{sR}\ \isafree{E}\ \isafree{ar}\ \isafree{lv}\ \isafree{ante}\ \isafree{K}\ \isafree{KP}\ \isafree{KD}\ \isafree{KL}}%
}%
\SNIP{SIGA-Paper-Statements:context:rga+53-0}{%
\isakeywordONE{context}\isamarkupfalse%
\ rga%
}%
\SNIP{SIGA-Paper-Statements:thm:acc-stage-ge-gen-0}{%
\isakeywordONE{thm}\isamarkupfalse%
\ acc{\isacharunderscore}{\kern0pt}stage{\isacharunderscore}{\kern0pt}ge{\isacharunderscore}{\kern0pt}gen%
\isanewline%
}%
\SNIP{SIGA-Paper-Statements:thm:acc-stage-ge-gen-1}{%
\isa{{\isasymlbrakk}\isaconst{Syntax{\isacharunderscore}{\kern0pt}Term{\isachardot}{\kern0pt}closed}\ \isavar{R}{\isacharsemicolon}{\kern0pt}\ {\isasymAnd}\isabound{s}\ \isabound{x}{\isachardot}{\kern0pt}\ {\isasymlbrakk}\isaconst{veb{\isacharunderscore}{\kern0pt}valid}\ \isabound{s}{\isacharsemicolon}{\kern0pt}\ \isaconst{veb{\isacharunderscore}{\kern0pt}valid}\ \isabound{x}{\isacharsemicolon}{\kern0pt}\ \isaconst{veb{\isacharunderscore}{\kern0pt}lt}\ \isabound{s}\ \isabound{x}{\isacharsemicolon}{\kern0pt}\ \isaconst{veb{\isacharunderscore}{\kern0pt}lt}\ \isabound{x}\ \isavar{B}{\isasymrbrakk}\ {\isasymLongrightarrow}\ {\isacharparenleft}{\kern0pt}\isavar{g}\ \isabound{s}{\isacharcomma}{\kern0pt}\ \isavar{g}\ \isabound{x}{\isacharparenright}{\kern0pt}\ {\isasymin}\ \isaconst{accRelN}\ \isavar{R}{\isacharsemicolon}{\kern0pt}\ \isaconst{veb{\isacharunderscore}{\kern0pt}valid}\ \isavar{x}{\isacharsemicolon}{\kern0pt}\ \isaconst{veb{\isacharunderscore}{\kern0pt}lt}\ \isavar{x}\ \isavar{B}{\isacharsemicolon}{\kern0pt}\ \isaconst{omvS}\ \isavar{{\isasymbeta}}\ {\isacharparenleft}{\kern0pt}\isaconst{trmAcc}\ \isavar{R}\ \isactrlbold {\isasymcdot}\ {\isacharparenleft}{\kern0pt}\isactrlbold n\isavar{g}\ \isavar{x}{\isacharparenright}{\kern0pt}{\isacharparenright}{\kern0pt}\ {\isasymlbrace}\isaconst{True}{\isasymrbrace}{\isasymrbrakk}\ {\isasymLongrightarrow}\ \isaconst{veb{\isacharunderscore}{\kern0pt}le}\ \isavar{x}\ \isavar{{\isasymbeta}}}%
}%
\SNIP{SIGA-Paper-Statements:thm:sgs-rel-bOpC-0}{%
\isakeywordONE{thm}\isamarkupfalse%
\ sgs{\isacharunderscore}{\kern0pt}rel{\isacharunderscore}{\kern0pt}bOpC%
\isanewline%
}%
\SNIP{SIGA-Paper-Statements:thm:sgs-rel-bOpC-1}{%
\isa{{\isasymlbrakk}\isaconst{veb{\isacharunderscore}{\kern0pt}valid}\ \isavar{s}{\isacharsemicolon}{\kern0pt}\ \isaconst{veb{\isacharunderscore}{\kern0pt}valid}\ \isavar{x}{\isacharsemicolon}{\kern0pt}\ \isaconst{veb{\isacharunderscore}{\kern0pt}lt}\ \isavar{s}\ \isavar{x}{\isacharsemicolon}{\kern0pt}\ \isaconst{veb{\isacharunderscore}{\kern0pt}lt}\ \isavar{x}\ \isaconst{veb{\isacharunderscore}{\kern0pt}pw}{\isasymrbrakk}\ {\isasymLongrightarrow}\ {\isacharparenleft}{\kern0pt}\isaconst{bh{\isacharunderscore}{\kern0pt}code}\ {\isacharparenleft}{\kern0pt}\isaconst{sgs{\isacharunderscore}{\kern0pt}unrd}\ {\isacharparenleft}{\kern0pt}\isaconst{sgs{\isacharunderscore}{\kern0pt}h}\ \isavar{s}{\isacharparenright}{\kern0pt}{\isacharparenright}{\kern0pt}{\isacharcomma}{\kern0pt}\ \isaconst{bh{\isacharunderscore}{\kern0pt}code}\ {\isacharparenleft}{\kern0pt}\isaconst{sgs{\isacharunderscore}{\kern0pt}unrd}\ {\isacharparenleft}{\kern0pt}\isaconst{sgs{\isacharunderscore}{\kern0pt}h}\ \isavar{x}{\isacharparenright}{\kern0pt}{\isacharparenright}{\kern0pt}{\isacharparenright}{\kern0pt}\ {\isasymin}\ \isaconst{accRelN}\ \isaconst{bOpC}}%
}%
\SNIP{SIGA-Paper-Statements:thm:sgs-rel-oOpC-0}{%
\isakeywordONE{thm}\isamarkupfalse%
\ sgs{\isacharunderscore}{\kern0pt}rel{\isacharunderscore}{\kern0pt}oOpC%
\isanewline%
}%
\SNIP{SIGA-Paper-Statements:thm:sgs-rel-oOpC-1}{%
\isa{{\isasymlbrakk}\isaconst{veb{\isacharunderscore}{\kern0pt}valid}\ \isavar{s}{\isacharsemicolon}{\kern0pt}\ \isaconst{veb{\isacharunderscore}{\kern0pt}valid}\ \isavar{x}{\isacharsemicolon}{\kern0pt}\ \isaconst{veb{\isacharunderscore}{\kern0pt}lt}\ \isavar{s}\ \isavar{x}{\isacharsemicolon}{\kern0pt}\ \isaconst{veb{\isacharunderscore}{\kern0pt}lt}\ \isavar{x}\ \isaconst{veb{\isacharunderscore}{\kern0pt}pw}{\isasymrbrakk}\ {\isasymLongrightarrow}\ {\isacharparenleft}{\kern0pt}\isaconst{ot{\isacharunderscore}{\kern0pt}code}\ {\isacharparenleft}{\kern0pt}\isaconst{sgs{\isacharunderscore}{\kern0pt}h}\ \isavar{s}{\isacharparenright}{\kern0pt}{\isacharcomma}{\kern0pt}\ \isaconst{ot{\isacharunderscore}{\kern0pt}code}\ {\isacharparenleft}{\kern0pt}\isaconst{sgs{\isacharunderscore}{\kern0pt}h}\ \isavar{x}{\isacharparenright}{\kern0pt}{\isacharparenright}{\kern0pt}\ {\isasymin}\ \isaconst{accRelN}\ \isaconst{oOpC}}%
}%
\SNIP{SIGA-Paper-Statements:thm:sgs-rel-oOpCK-0}{%
\isakeywordONE{thm}\isamarkupfalse%
\ sgs{\isacharunderscore}{\kern0pt}rel{\isacharunderscore}{\kern0pt}oOpCK%
\isanewline%
}%
\SNIP{SIGA-Paper-Statements:thm:sgs-rel-oOpCK-1}{%
\isa{{\isasymlbrakk}\isaconst{veb{\isacharunderscore}{\kern0pt}valid}\ \isavar{s}{\isacharsemicolon}{\kern0pt}\ \isaconst{veb{\isacharunderscore}{\kern0pt}valid}\ \isavar{x}{\isacharsemicolon}{\kern0pt}\ \isaconst{veb{\isacharunderscore}{\kern0pt}lt}\ \isavar{s}\ \isavar{x}{\isacharsemicolon}{\kern0pt}\ \isaconst{veb{\isacharunderscore}{\kern0pt}lt}\ \isavar{x}\ \isaconst{veb{\isacharunderscore}{\kern0pt}pw}{\isacharsemicolon}{\kern0pt}\ {\isadigit{0}}\ {\isacharless}{\kern0pt}\ \isavar{k}{\isasymrbrakk}\ {\isasymLongrightarrow}\ {\isacharparenleft}{\kern0pt}\isaconst{ot{\isacharunderscore}{\kern0pt}code}\ {\isacharparenleft}{\kern0pt}\isaconst{sgs{\isacharunderscore}{\kern0pt}h}\ \isavar{s}{\isacharparenright}{\kern0pt}{\isacharcomma}{\kern0pt}\ \isaconst{ot{\isacharunderscore}{\kern0pt}code}\ {\isacharparenleft}{\kern0pt}\isaconst{sgs{\isacharunderscore}{\kern0pt}h}\ \isavar{x}{\isacharparenright}{\kern0pt}{\isacharparenright}{\kern0pt}\ {\isasymin}\ \isaconst{accRelN}\ {\isacharparenleft}{\kern0pt}\isaconst{oOpCK}\ \isavar{k}{\isacharparenright}{\kern0pt}}%
}%
\SNIP{SIGA-Paper-Statements:thm:sgsq-accRelN-pk-0}{%
\isakeywordONE{thm}\isamarkupfalse%
\ sgsq{\isacharunderscore}{\kern0pt}accRelN{\isacharunderscore}{\kern0pt}pk%
\isanewline%
}%
\SNIP{SIGA-Paper-Statements:thm:sgsq-accRelN-pk-1}{%
\isa{\isaconst{pk{\isacharunderscore}{\kern0pt}lt}\ \isavar{F}\ \isavar{a}\ \isavar{b}\ {\isasymLongrightarrow}\ {\isacharparenleft}{\kern0pt}\isavar{a}{\isacharcomma}{\kern0pt}\ \isavar{b}{\isacharparenright}{\kern0pt}\ {\isasymin}\ \isaconst{accRelN}\ {\isacharparenleft}{\kern0pt}\isaconst{pkR}\ \isavar{F}{\isacharparenright}{\kern0pt}}%
}%
\SNIP{SIGA-Paper-Statements:thm:sgq-k-inst-0}{%
\isakeywordONE{thm}\isamarkupfalse%
\ sgq{\isacharunderscore}{\kern0pt}k{\isacharunderscore}{\kern0pt}inst%
\isanewline%
}%
\SNIP{SIGA-Paper-Statements:thm:sgq-k-inst-1}{%
\isa{\isaconst{sgl{\isacharunderscore}{\kern0pt}k}\ {\isacharparenleft}{\kern0pt}{\isasymlambda}{\isacharunderscore}{\kern0pt}{\isachardot}{\kern0pt}\ \isaconst{pk{\isacharunderscore}{\kern0pt}lt}\ {\isacharparenleft}{\kern0pt}\isaconst{pjLtIdx}\ \isaconst{otqVIdx}\ \isaconst{otq{\isadigit{3}}Idx}{\isacharparenright}{\kern0pt}{\isacharparenright}{\kern0pt}\ {\isacharparenleft}{\kern0pt}{\isasymlambda}{\isacharunderscore}{\kern0pt}{\isachardot}{\kern0pt}\ \isaconst{pkR}\ {\isacharparenleft}{\kern0pt}\isaconst{pjLtIdx}\ \isaconst{otqVIdx}\ \isaconst{otq{\isadigit{3}}Idx}{\isacharparenright}{\kern0pt}{\isacharparenright}{\kern0pt}\ {\isacharbraceleft}{\kern0pt}{\isadigit{1}}{\isadigit{0}}{\isacharcomma}{\kern0pt}\ {\isadigit{1}}{\isadigit{1}}{\isacharcomma}{\kern0pt}\ {\isadigit{1}}{\isadigit{2}}{\isacharcomma}{\kern0pt}\ {\isadigit{1}}{\isadigit{3}}{\isacharbraceright}{\kern0pt}\ \isaconst{sgl{\isacharunderscore}{\kern0pt}ar{\isadigit{0}}}\ \isaconst{sgl{\isacharunderscore}{\kern0pt}rk{\isadigit{0}}}\ \isaconst{sgq{\isacharunderscore}{\kern0pt}ante{\isadigit{0}}}\ {\isadigit{1}}{\isadigit{0}}}%
}%
\SNIP{SIGA-Paper-Statements:thm:sgq-tab-0}{%
\isakeywordONE{thm}\isamarkupfalse%
\ sgq{\isacharunderscore}{\kern0pt}tab%
\isanewline%
}%
\SNIP{SIGA-Paper-Statements:thm:sgq-tab-1}{%
\isa{\isaconst{sri{\isacharunderscore}{\kern0pt}tab}\ {\isacharparenleft}{\kern0pt}{\isasymlambda}{\isacharunderscore}{\kern0pt}{\isachardot}{\kern0pt}\ \isaconst{pk{\isacharunderscore}{\kern0pt}lt}\ {\isacharparenleft}{\kern0pt}\isaconst{pjLtIdx}\ \isaconst{otqVIdx}\ \isaconst{otq{\isadigit{3}}Idx}{\isacharparenright}{\kern0pt}{\isacharparenright}{\kern0pt}\ {\isacharparenleft}{\kern0pt}{\isasymlambda}{\isacharunderscore}{\kern0pt}{\isachardot}{\kern0pt}\ \isaconst{pkR}\ {\isacharparenleft}{\kern0pt}\isaconst{pjLtIdx}\ \isaconst{otqVIdx}\ \isaconst{otq{\isadigit{3}}Idx}{\isacharparenright}{\kern0pt}{\isacharparenright}{\kern0pt}\ {\isacharbraceleft}{\kern0pt}{\isadigit{1}}{\isadigit{0}}{\isacharcomma}{\kern0pt}\ {\isadigit{1}}{\isadigit{1}}{\isacharcomma}{\kern0pt}\ {\isadigit{1}}{\isadigit{2}}{\isacharcomma}{\kern0pt}\ {\isadigit{1}}{\isadigit{3}}{\isacharbraceright}{\kern0pt}\ \isaconst{sgl{\isacharunderscore}{\kern0pt}ar{\isadigit{0}}}\ \isaconst{sgl{\isacharunderscore}{\kern0pt}rk{\isadigit{0}}}\ \isaconst{sgq{\isacharunderscore}{\kern0pt}ante{\isadigit{0}}}}%
}%
\SNIP{SIGA-Paper-Statements:thm:sgs-emb-0}{%
\isakeywordONE{thm}\isamarkupfalse%
\ sgs{\isacharunderscore}{\kern0pt}emb%
\isanewline%
}%
\SNIP{SIGA-Paper-Statements:thm:sgs-emb-1}{%
\isa{{\isasymlbrakk}\isaconst{veb{\isacharunderscore}{\kern0pt}valid}\ \isavar{s}{\isacharsemicolon}{\kern0pt}\ \isaconst{veb{\isacharunderscore}{\kern0pt}valid}\ \isavar{x}{\isacharsemicolon}{\kern0pt}\ \isaconst{veb{\isacharunderscore}{\kern0pt}lt}\ \isavar{s}\ \isavar{x}{\isacharsemicolon}{\kern0pt}\ \isaconst{veb{\isacharunderscore}{\kern0pt}lt}\ \isavar{x}\ \isaconst{rga{\isachardot}{\kern0pt}veb{\isacharunderscore}{\kern0pt}pw}{\isasymrbrakk}\ {\isasymLongrightarrow}\ \isaconst{ot{\isacharunderscore}{\kern0pt}lt}\ {\isacharparenleft}{\kern0pt}\isaconst{sgs{\isacharunderscore}{\kern0pt}h}\ \isavar{s}{\isacharparenright}{\kern0pt}\ {\isacharparenleft}{\kern0pt}\isaconst{sgs{\isacharunderscore}{\kern0pt}h}\ \isavar{x}{\isacharparenright}{\kern0pt}\isasep\isanewline
}%
\SNIP{SIGA-Paper-Statements:thm:sgs-emb-2}{%
{\isasymlbrakk}\isaconst{veb{\isacharunderscore}{\kern0pt}valid}\ \isavar{s}{\isacharsemicolon}{\kern0pt}\ \isaconst{veb{\isacharunderscore}{\kern0pt}valid}\ \isavar{x}{\isacharsemicolon}{\kern0pt}\ \isaconst{veb{\isacharunderscore}{\kern0pt}lt}\ \isavar{s}\ \isavar{x}{\isacharsemicolon}{\kern0pt}\ \isaconst{veb{\isacharunderscore}{\kern0pt}lt}\ \isavar{x}\ \isaconst{rga{\isachardot}{\kern0pt}veb{\isacharunderscore}{\kern0pt}pw}{\isasymrbrakk}\ {\isasymLongrightarrow}\ \isaconst{ot{\isacharunderscore}{\kern0pt}valid}\ {\isacharparenleft}{\kern0pt}\isaconst{sgs{\isacharunderscore}{\kern0pt}h}\ \isavar{s}{\isacharparenright}{\kern0pt}\isasep\isanewline
}%
\SNIP{SIGA-Paper-Statements:thm:sgs-emb-3}{%
{\isasymlbrakk}\isaconst{veb{\isacharunderscore}{\kern0pt}valid}\ \isavar{s}{\isacharsemicolon}{\kern0pt}\ \isaconst{veb{\isacharunderscore}{\kern0pt}valid}\ \isavar{x}{\isacharsemicolon}{\kern0pt}\ \isaconst{veb{\isacharunderscore}{\kern0pt}lt}\ \isavar{s}\ \isavar{x}{\isacharsemicolon}{\kern0pt}\ \isaconst{veb{\isacharunderscore}{\kern0pt}lt}\ \isavar{x}\ \isaconst{rga{\isachardot}{\kern0pt}veb{\isacharunderscore}{\kern0pt}pw}{\isasymrbrakk}\ {\isasymLongrightarrow}\ \isaconst{ot{\isacharunderscore}{\kern0pt}cnt}\ {\isacharparenleft}{\kern0pt}\isaconst{sgs{\isacharunderscore}{\kern0pt}h}\ \isavar{s}{\isacharparenright}{\kern0pt}\isasep\isanewline
}%
\SNIP{SIGA-Paper-Statements:thm:sgs-emb-4}{%
{\isasymlbrakk}\isaconst{veb{\isacharunderscore}{\kern0pt}valid}\ \isavar{s}{\isacharsemicolon}{\kern0pt}\ \isaconst{veb{\isacharunderscore}{\kern0pt}valid}\ \isavar{x}{\isacharsemicolon}{\kern0pt}\ \isaconst{veb{\isacharunderscore}{\kern0pt}lt}\ \isavar{s}\ \isavar{x}{\isacharsemicolon}{\kern0pt}\ \isaconst{veb{\isacharunderscore}{\kern0pt}lt}\ \isavar{x}\ \isaconst{rga{\isachardot}{\kern0pt}veb{\isacharunderscore}{\kern0pt}pw}{\isasymrbrakk}\ {\isasymLongrightarrow}\ \isaconst{ot{\isacharunderscore}{\kern0pt}lvb}\ {\isadigit{1}}\ {\isacharparenleft}{\kern0pt}\isaconst{sgs{\isacharunderscore}{\kern0pt}h}\ \isavar{s}{\isacharparenright}{\kern0pt}\isasep\isanewline
}%
\SNIP{SIGA-Paper-Statements:thm:sgs-emb-5}{%
{\isasymlbrakk}\isaconst{veb{\isacharunderscore}{\kern0pt}valid}\ \isavar{s}{\isacharsemicolon}{\kern0pt}\ \isaconst{veb{\isacharunderscore}{\kern0pt}valid}\ \isavar{x}{\isacharsemicolon}{\kern0pt}\ \isaconst{veb{\isacharunderscore}{\kern0pt}lt}\ \isavar{s}\ \isavar{x}{\isacharsemicolon}{\kern0pt}\ \isaconst{veb{\isacharunderscore}{\kern0pt}lt}\ \isavar{x}\ \isaconst{rga{\isachardot}{\kern0pt}veb{\isacharunderscore}{\kern0pt}pw}{\isasymrbrakk}\ {\isasymLongrightarrow}\ \isaconst{ot{\isacharunderscore}{\kern0pt}valid}\ {\isacharparenleft}{\kern0pt}\isaconst{sgs{\isacharunderscore}{\kern0pt}h}\ \isavar{x}{\isacharparenright}{\kern0pt}\isasep\isanewline
}%
\SNIP{SIGA-Paper-Statements:thm:sgs-emb-6}{%
{\isasymlbrakk}\isaconst{veb{\isacharunderscore}{\kern0pt}valid}\ \isavar{s}{\isacharsemicolon}{\kern0pt}\ \isaconst{veb{\isacharunderscore}{\kern0pt}valid}\ \isavar{x}{\isacharsemicolon}{\kern0pt}\ \isaconst{veb{\isacharunderscore}{\kern0pt}lt}\ \isavar{s}\ \isavar{x}{\isacharsemicolon}{\kern0pt}\ \isaconst{veb{\isacharunderscore}{\kern0pt}lt}\ \isavar{x}\ \isaconst{rga{\isachardot}{\kern0pt}veb{\isacharunderscore}{\kern0pt}pw}{\isasymrbrakk}\ {\isasymLongrightarrow}\ \isaconst{ot{\isacharunderscore}{\kern0pt}cnt}\ {\isacharparenleft}{\kern0pt}\isaconst{sgs{\isacharunderscore}{\kern0pt}h}\ \isavar{x}{\isacharparenright}{\kern0pt}\isasep\isanewline
}%
\SNIP{SIGA-Paper-Statements:thm:sgs-emb-7}{%
{\isasymlbrakk}\isaconst{veb{\isacharunderscore}{\kern0pt}valid}\ \isavar{s}{\isacharsemicolon}{\kern0pt}\ \isaconst{veb{\isacharunderscore}{\kern0pt}valid}\ \isavar{x}{\isacharsemicolon}{\kern0pt}\ \isaconst{veb{\isacharunderscore}{\kern0pt}lt}\ \isavar{s}\ \isavar{x}{\isacharsemicolon}{\kern0pt}\ \isaconst{veb{\isacharunderscore}{\kern0pt}lt}\ \isavar{x}\ \isaconst{rga{\isachardot}{\kern0pt}veb{\isacharunderscore}{\kern0pt}pw}{\isasymrbrakk}\ {\isasymLongrightarrow}\ \isaconst{ot{\isacharunderscore}{\kern0pt}lvb}\ {\isadigit{1}}\ {\isacharparenleft}{\kern0pt}\isaconst{sgs{\isacharunderscore}{\kern0pt}h}\ \isavar{x}{\isacharparenright}{\kern0pt}}%
}%
\SNIP{SIGA-Paper-Statements:context:sgb-ex+2-0}{%
\isakeywordONE{context}\isamarkupfalse%
\ sgb{\isacharunderscore}{\kern0pt}ex%
}%
\SNIP{SIGA-Paper-Statements:thm:sgb-m-all-0}{%
\isakeywordONE{thm}\isamarkupfalse%
\ sgb{\isacharunderscore}{\kern0pt}m{\isacharunderscore}{\kern0pt}all%
\isanewline%
}%
\SNIP{SIGA-Paper-Statements:thm:sgb-m-all-1}{%
\isa{{\isasymlbrakk}\isaconst{wfcW}\ {\isacharparenleft}{\kern0pt}\isaconst{wftx}\ \isafree{E}{\isacharparenright}{\kern0pt}\ \isavar{{\isasymGamma}}{\isacharsemicolon}{\kern0pt}\ \isavar{{\isasymGamma}}\ {\isasymVdash}\ \isavar{y}\ \isactrlbold N{\isacharsemicolon}{\kern0pt}\ \isavar{{\isasymGamma}}\ {\isasymVdash}\ \isaconst{CanBT}\ \isavar{y}\ \isactrlbold {\isacharequal}{\kern0pt}\ \isavar{y}{\isacharsemicolon}{\kern0pt}\ \isavar{{\isasymGamma}}\ {\isasymVdash}\ \isactrlbold {\isasymnot}\isaconst{cmp}\ \isaconst{prBV}\ \isactrlbold {\isasymcdot}\ \isavar{y}\ \isactrlbold {\isasymcdot}\ \isactrlbold {\isadigit{0}}\ \isactrlbold {\isacharequal}{\kern0pt}\ \isactrlbold {\isadigit{0}}{\isasymrbrakk}\ {\isasymLongrightarrow}\ \isavar{{\isasymGamma}}\ {\isasymVdash}\ \isaconst{bAcc}\ \isactrlbold {\isasymcdot}\ {\isacharparenleft}{\kern0pt}\isaconst{cmp}\ \isaconst{prKm}\ \isactrlbold {\isasymcdot}\ \isavar{y}\ \isactrlbold {\isasymcdot}\ \isactrlbold {\isadigit{0}}{\isacharparenright}{\kern0pt}}%
}%
\SNIP{SIGA-Paper-Statements:thm:sgb-TI-0}{%
\isakeywordONE{thm}\isamarkupfalse%
\ sgb{\isacharunderscore}{\kern0pt}TI%
\isanewline%
}%
\SNIP{SIGA-Paper-Statements:thm:sgb-TI-1}{%
\isa{{\isasymlbrakk}\isaconst{wfcW}\ {\isacharparenleft}{\kern0pt}\isaconst{wftx}\ \isafree{E}{\isacharparenright}{\kern0pt}\ \isavar{{\isasymGamma}}{\isacharsemicolon}{\kern0pt}\ \isaconst{wftx}\ \isafree{E}\ \isavar{c}{\isacharsemicolon}{\kern0pt}\ \isavar{{\isasymGamma}}\ {\isasymturnstile}\ \isaconst{sgf{\isacharunderscore}{\kern0pt}accW}\ \isactrlbold {\isasymcdot}\ \isavar{x}{\isacharsemicolon}{\kern0pt}\ \isavar{{\isasymGamma}}\ {\isasymVdash}\ \isavar{x}\ \isactrlbold N{\isacharsemicolon}{\kern0pt}\ {\isasymAnd}\isabound{{\isasymDelta}}\ \isabound{z}{\isachardot}{\kern0pt}\ {\isasymlbrakk}\isaconst{wfcW}\ {\isacharparenleft}{\kern0pt}\isaconst{wftx}\ \isafree{E}{\isacharparenright}{\kern0pt}\ \isabound{{\isasymDelta}}{\isacharsemicolon}{\kern0pt}\ \isaconst{sgv{\isacharunderscore}{\kern0pt}ext}\ \isavar{{\isasymGamma}}\ \isabound{{\isasymDelta}}{\isacharsemicolon}{\kern0pt}\ \isabound{{\isasymDelta}}\ {\isasymVdash}\ \isabound{z}\ \isactrlbold N{\isacharsemicolon}{\kern0pt}\ \isabound{{\isasymDelta}}\ {\isasymturnstile}\ \isaconst{sgf{\isacharunderscore}{\kern0pt}accBd}\ \isabound{z}\ {\isacharparenleft}{\kern0pt}\isactrlbold {\isasymlambda}\isavar{c}{\isacharparenright}{\kern0pt}{\isasymrbrakk}\ {\isasymLongrightarrow}\ \isabound{{\isasymDelta}}\ {\isasymturnstile}\ \isaconst{bsub}\ \isabound{z}\ \isavar{c}{\isasymrbrakk}\ {\isasymLongrightarrow}\ \isavar{{\isasymGamma}}\ {\isasymturnstile}\ \isaconst{bsub}\ \isavar{x}\ \isavar{c}}%
}%
\SNIP{SIGA-Paper-Statements:thm:sgb-IH-0}{%
\isakeywordONE{thm}\isamarkupfalse%
\ sgb{\isacharunderscore}{\kern0pt}IH%
\isanewline%
}%
\SNIP{SIGA-Paper-Statements:thm:sgb-IH-1}{%
\isa{{\isasymlbrakk}\isavar{{\isasymDelta}}\ {\isasymturnstile}\ \isaconst{sgf{\isacharunderscore}{\kern0pt}accBd}\ \isavar{z}\ {\isacharparenleft}{\kern0pt}\isactrlbold {\isasymlambda}\isavar{c}{\isacharparenright}{\kern0pt}{\isacharsemicolon}{\kern0pt}\ \isavar{{\isasymDelta}}\ {\isasymVdash}\ \isavar{j}\ \isactrlbold N{\isacharsemicolon}{\kern0pt}\ \isavar{{\isasymDelta}}\ {\isasymVdash}\ \isaconst{bR{\isadigit{1}}}\ \isactrlbold {\isasymcdot}\ \isavar{j}\ \isactrlbold {\isasymcdot}\ \isavar{z}{\isasymrbrakk}\ {\isasymLongrightarrow}\ \isavar{{\isasymDelta}}\ {\isasymturnstile}\ \isaconst{bsub}\ \isavar{j}\ \isavar{c}}%
}%
\SNIP{SIGA-Paper-Statements:context:sgf-host0-0}{%
\isakeywordONE{context}\isamarkupfalse%
\ sgf{\isacharunderscore}{\kern0pt}host{\isadigit{0}}%
}%
\SNIP{SIGA-Paper-Statements:thm:sgo-cTI-0}{%
\isakeywordONE{thm}\isamarkupfalse%
\ sgo{\isacharunderscore}{\kern0pt}cTI%
\isanewline%
}%
\SNIP{SIGA-Paper-Statements:thm:sgo-cTI-1}{%
\isa{{\isasymlbrakk}\isavar{c}\ {\isasymin}\ \isafree{E}{\isacharsemicolon}{\kern0pt}\ \isafree{ar}\ \isavar{c}\ {\isacharequal}{\kern0pt}\ {\isadigit{2}}{\isacharsemicolon}{\kern0pt}\ \isaconst{wfcW}\ {\isacharparenleft}{\kern0pt}\isaconst{wftx}\ \isafree{E}{\isacharparenright}{\kern0pt}\ \isavar{{\isasymGamma}}{\isacharsemicolon}{\kern0pt}\ \isaconst{wftx}\ \isafree{E}\ \isavar{C}{\isacharsemicolon}{\kern0pt}\ \isavar{{\isasymGamma}}\ {\isasymturnstile}\ \isaconst{sgo{\isacharunderscore}{\kern0pt}accW}\ \isavar{c}\ \isactrlbold {\isasymcdot}\ \isavar{x}{\isacharsemicolon}{\kern0pt}\ \isavar{{\isasymGamma}}\ {\isasymVdash}\ \isavar{x}\ \isactrlbold N{\isacharsemicolon}{\kern0pt}\ {\isasymAnd}\isabound{{\isasymDelta}}\ \isabound{z}{\isachardot}{\kern0pt}\ {\isasymlbrakk}\isaconst{wfcW}\ {\isacharparenleft}{\kern0pt}\isaconst{wftx}\ \isafree{E}{\isacharparenright}{\kern0pt}\ \isabound{{\isasymDelta}}{\isacharsemicolon}{\kern0pt}\ \isaconst{sgv{\isacharunderscore}{\kern0pt}ext}\ \isavar{{\isasymGamma}}\ \isabound{{\isasymDelta}}{\isacharsemicolon}{\kern0pt}\ \isabound{{\isasymDelta}}\ {\isasymVdash}\ \isabound{z}\ \isactrlbold N{\isacharsemicolon}{\kern0pt}\ \isabound{{\isasymDelta}}\ {\isasymturnstile}\ \isaconst{sgo{\isacharunderscore}{\kern0pt}Bd}\ \isavar{c}\ \isabound{z}\ {\isacharparenleft}{\kern0pt}\isactrlbold {\isasymlambda}\isavar{C}{\isacharparenright}{\kern0pt}{\isasymrbrakk}\ {\isasymLongrightarrow}\ \isabound{{\isasymDelta}}\ {\isasymturnstile}\ \isaconst{bsub}\ \isabound{z}\ \isavar{C}{\isasymrbrakk}\ {\isasymLongrightarrow}\ \isavar{{\isasymGamma}}\ {\isasymturnstile}\ \isaconst{bsub}\ \isavar{x}\ \isavar{C}}%
}%
\SNIP{SIGA-Paper-Statements:thm:sgo-cIH-0}{%
\isakeywordONE{thm}\isamarkupfalse%
\ sgo{\isacharunderscore}{\kern0pt}cIH%
\isanewline%
}%
\SNIP{SIGA-Paper-Statements:thm:sgo-cIH-1}{%
\isa{{\isasymlbrakk}\isavar{c}\ {\isasymin}\ \isafree{E}{\isacharsemicolon}{\kern0pt}\ \isafree{ar}\ \isavar{c}\ {\isacharequal}{\kern0pt}\ {\isadigit{2}}{\isacharsemicolon}{\kern0pt}\ \isavar{{\isasymDelta}}\ {\isasymturnstile}\ \isaconst{sgo{\isacharunderscore}{\kern0pt}Bd}\ \isavar{c}\ \isavar{z}\ {\isacharparenleft}{\kern0pt}\isactrlbold {\isasymlambda}\isavar{C}{\isacharparenright}{\kern0pt}{\isacharsemicolon}{\kern0pt}\ \isavar{{\isasymDelta}}\ {\isasymVdash}\ \isavar{j}\ \isactrlbold N{\isacharsemicolon}{\kern0pt}\ \isavar{{\isasymDelta}}\ {\isasymturnstile}\ \isafree{ante}\ \isavar{c}\ {\isacharbrackleft}{\kern0pt}\isavar{z}{\isacharcomma}{\kern0pt}\ \isavar{j}{\isacharbrackright}{\kern0pt}{\isasymrbrakk}\ {\isasymLongrightarrow}\ \isavar{{\isasymDelta}}\ {\isasymturnstile}\ \isaconst{bsub}\ \isavar{j}\ \isavar{C}}%
}%
\SNIP{SIGA-Paper-Statements:context:sgl-k-0}{%
\isakeywordONE{context}\isamarkupfalse%
\ sgl{\isacharunderscore}{\kern0pt}k%
}%
\SNIP{SIGA-Paper-Statements:thm:sgl-WTI-0}{%
\isakeywordONE{thm}\isamarkupfalse%
\ sgl{\isacharunderscore}{\kern0pt}WTI%
\isanewline%
}%
\SNIP{SIGA-Paper-Statements:thm:sgl-WTI-1}{%
\isa{{\isasymlbrakk}\isaconst{wfcW}\ {\isacharparenleft}{\kern0pt}\isaconst{wftx}\ \isafree{E}{\isacharparenright}{\kern0pt}\ \isavar{{\isasymGamma}}{\isacharsemicolon}{\kern0pt}\ \isaconst{wftx}\ \isafree{E}\ \isavar{C}{\isacharsemicolon}{\kern0pt}\ \isavar{{\isasymGamma}}\ {\isasymturnstile}\ \isaconst{local{\isachardot}{\kern0pt}W}\ \isavar{u}\ \isactrlbold {\isasymcdot}\ \isavar{x}{\isacharsemicolon}{\kern0pt}\ \isavar{{\isasymGamma}}\ {\isasymVdash}\ \isavar{u}\ \isactrlbold N{\isacharsemicolon}{\kern0pt}\ \isavar{{\isasymGamma}}\ {\isasymVdash}\ \isavar{x}\ \isactrlbold N{\isacharsemicolon}{\kern0pt}\ {\isasymAnd}\isabound{{\isasymDelta}}\ \isabound{z}{\isachardot}{\kern0pt}\ {\isasymlbrakk}\isaconst{wfcW}\ {\isacharparenleft}{\kern0pt}\isaconst{wftx}\ \isafree{E}{\isacharparenright}{\kern0pt}\ \isabound{{\isasymDelta}}{\isacharsemicolon}{\kern0pt}\ \isaconst{sgv{\isacharunderscore}{\kern0pt}ext}\ \isavar{{\isasymGamma}}\ \isabound{{\isasymDelta}}{\isacharsemicolon}{\kern0pt}\ \isabound{{\isasymDelta}}\ {\isasymVdash}\ \isabound{z}\ \isactrlbold N{\isacharsemicolon}{\kern0pt}\ \isabound{{\isasymDelta}}\ {\isasymturnstile}\ \isaconst{sgl{\isacharunderscore}{\kern0pt}Rb}\ \isafree{K}\ \isavar{u}\ \isabound{z}\ {\isacharparenleft}{\kern0pt}\isactrlbold {\isasymlambda}\isavar{C}{\isacharparenright}{\kern0pt}{\isasymrbrakk}\ {\isasymLongrightarrow}\ \isabound{{\isasymDelta}}\ {\isasymturnstile}\ \isaconst{bsub}\ \isabound{z}\ \isavar{C}{\isasymrbrakk}\ {\isasymLongrightarrow}\ \isavar{{\isasymGamma}}\ {\isasymturnstile}\ \isaconst{bsub}\ \isavar{x}\ \isavar{C}}%
}%
\SNIP{SIGA-Paper-Statements:thm:sgl-WIH-0}{%
\isakeywordONE{thm}\isamarkupfalse%
\ sgl{\isacharunderscore}{\kern0pt}WIH%
\isanewline%
}%
\SNIP{SIGA-Paper-Statements:thm:sgl-WIH-1}{%
\isa{{\isasymlbrakk}\isavar{{\isasymDelta}}\ {\isasymturnstile}\ \isaconst{sgl{\isacharunderscore}{\kern0pt}Rb}\ \isafree{K}\ \isavar{u}\ \isavar{z}\ {\isacharparenleft}{\kern0pt}\isactrlbold {\isasymlambda}\isavar{C}{\isacharparenright}{\kern0pt}{\isacharsemicolon}{\kern0pt}\ \isavar{{\isasymDelta}}\ {\isasymVdash}\ \isavar{j}\ \isactrlbold N{\isacharsemicolon}{\kern0pt}\ \isavar{{\isasymDelta}}\ {\isasymturnstile}\ \isafree{ante}\ \isafree{K}\ {\isacharbrackleft}{\kern0pt}\isavar{u}{\isacharcomma}{\kern0pt}\ \isavar{z}{\isacharcomma}{\kern0pt}\ \isavar{j}{\isacharbrackright}{\kern0pt}{\isasymrbrakk}\ {\isasymLongrightarrow}\ \isavar{{\isasymDelta}}\ {\isasymturnstile}\ \isaconst{bsub}\ \isavar{j}\ \isavar{C}}%
}%
\SNIP{SIGA-Paper-Statements:context:sgf-host+8-0}{%
\isakeywordONE{context}\isamarkupfalse%
\ sgf{\isacharunderscore}{\kern0pt}host%
}%
\SNIP{SIGA-Paper-Statements:thm:sgcw-WF-T-0}{%
\isakeywordONE{thm}\isamarkupfalse%
\ sgcw{\isacharunderscore}{\kern0pt}WF{\isacharunderscore}{\kern0pt}T%
\isanewline%
}%
\SNIP{SIGA-Paper-Statements:thm:sgcw-WF-T-1}{%
\isa{{\isasymemptyset}\ {\isasymturnstile}\ \isactrlbold A\ \isactrlbold {\isasymcdot}\ {\isacharparenleft}{\kern0pt}\isactrlbold {\isasymlambda}\isaconst{sri{\isacharunderscore}{\kern0pt}acc}\ {\isacharparenleft}{\kern0pt}\isaconst{pkR}\ {\isacharparenleft}{\kern0pt}\isaconst{pjLtIdx}\ \isaconst{otqVIdx}\ \isaconst{otq{\isadigit{3}}Idx}{\isacharparenright}{\kern0pt}{\isacharparenright}{\kern0pt}\ \isactrlbold {\isasymcdot}\ \isactrlbold v\isactrlsub {\isadigit{0}}{\isacharparenright}{\kern0pt}\ {\isasymLongrightarrow}\ {\isasymemptyset}\ {\isasymturnstile}\ \isaconst{trmWF}\ \isaconst{trmNatD}\ {\isacharparenleft}{\kern0pt}\isaconst{pkR}\ {\isacharparenleft}{\kern0pt}\isaconst{pjLtIdx}\ \isaconst{otqVIdx}\ \isaconst{otq{\isadigit{3}}Idx}{\isacharparenright}{\kern0pt}{\isacharparenright}{\kern0pt}}%
}%
\SNIP{SIGA-Paper-Statements:context:sgf-host+9-0}{%
\isakeywordONE{context}\isamarkupfalse%
\ sgf{\isacharunderscore}{\kern0pt}host%
}%
\SNIP{SIGA-Paper-Statements:thm:sgc-via-0}{%
\isakeywordONE{thm}\isamarkupfalse%
\ sgc{\isacharunderscore}{\kern0pt}via%
\isanewline%
}%
\SNIP{SIGA-Paper-Statements:thm:sgc-via-1}{%
\isa{{\isasymlbrakk}{\isasymAnd}\isabound{{\isasymDelta}}{\isachardot}{\kern0pt}\ {\isasymlbrakk}\isaconst{wfc}\ \isabound{{\isasymDelta}}{\isacharsemicolon}{\kern0pt}\ {\isasymAnd}\isabound{a}{\isachardot}{\kern0pt}\ \isabound{a}\ {\isasymin}\ \isaconst{set}\ \isavar{as}\ {\isasymLongrightarrow}\ \isaconst{entails}\ \isabound{{\isasymDelta}}\ \isabound{a}{\isasymrbrakk}\ {\isasymLongrightarrow}\ \isaconst{entails}\ \isabound{{\isasymDelta}}\ \isavar{c}{\isacharsemicolon}{\kern0pt}\ {\isasymAnd}\isabound{a}{\isachardot}{\kern0pt}\ \isabound{a}\ {\isasymin}\ \isaconst{set}\ \isavar{as}\ {\isasymLongrightarrow}\ \isavar{{\isasymGamma}}\ {\isasymVdash}\ \isabound{a}{\isasymrbrakk}\ {\isasymLongrightarrow}\ \isavar{{\isasymGamma}}\ {\isasymVdash}\ \isavar{c}}%
}%
\SNIP{SIGA-Paper-Statements:thm:sgc-GTI-of-WF-R-0}{%
\isakeywordONE{thm}\isamarkupfalse%
\ sgc{\isacharunderscore}{\kern0pt}GTI{\isacharunderscore}{\kern0pt}of{\isacharunderscore}{\kern0pt}WF{\isacharunderscore}{\kern0pt}R%
\isanewline%
}%
\SNIP{SIGA-Paper-Statements:thm:sgc-GTI-of-WF-R-1}{%
\isa{{\isasymlbrakk}\isaconst{Syntax{\isacharunderscore}{\kern0pt}Term{\isachardot}{\kern0pt}closed}\ \isavar{F}{\isacharsemicolon}{\kern0pt}\ \isaconst{Syntax{\isacharunderscore}{\kern0pt}Term{\isachardot}{\kern0pt}closed}\ \isavar{od}{\isacharsemicolon}{\kern0pt}\ \isaconst{Syntax{\isacharunderscore}{\kern0pt}Term{\isachardot}{\kern0pt}closed}\ \isavar{lt}{\isacharsemicolon}{\kern0pt}\ \isaconst{Syntax{\isacharunderscore}{\kern0pt}Term{\isachardot}{\kern0pt}closed}\ \isavar{R}{\isacharsemicolon}{\kern0pt}\ \isaconst{wft}\ \isavar{F}{\isacharsemicolon}{\kern0pt}\ \isaconst{wft}\ \isavar{od}{\isacharsemicolon}{\kern0pt}\ \isaconst{wft}\ \isavar{lt}{\isacharsemicolon}{\kern0pt}\ \isaconst{wft}\ \isavar{R}{\isacharsemicolon}{\kern0pt}\ \isaconst{entails}\ {\isasymemptyset}\ {\isacharparenleft}{\kern0pt}\isaconst{gzItTF}\ \isavar{F}{\isacharparenright}{\kern0pt}{\isacharsemicolon}{\kern0pt}\ \isaconst{entails}\ {\isasymemptyset}\ {\isacharparenleft}{\kern0pt}\isactrlbold A\ \isactrlbold {\isasymcdot}\ {\isacharparenleft}{\kern0pt}\isactrlbold {\isasymlambda}{\isacharparenleft}{\kern0pt}\isavar{od}\ \isactrlbold {\isasymcdot}\ \isactrlbold v\isactrlsub {\isadigit{0}}\ \isactrlbold N{\isacharparenright}{\kern0pt}{\isacharparenright}{\kern0pt}{\isacharparenright}{\kern0pt}{\isacharsemicolon}{\kern0pt}\ \isaconst{entails}\ {\isasymemptyset}\ {\isacharparenleft}{\kern0pt}\isaconst{gzCmpR}\ \isavar{R}\ \isavar{lt}{\isacharparenright}{\kern0pt}{\isacharsemicolon}{\kern0pt}\ \isaconst{wfcW}\ {\isacharparenleft}{\kern0pt}\isaconst{wftx}\ \isafree{E}{\isacharparenright}{\kern0pt}\ \isavar{{\isasymGamma}}{\isacharsemicolon}{\kern0pt}\ \isavar{{\isasymGamma}}\ {\isasymVdash}\ \isaconst{trmWF}\ \isaconst{trmNatD}\ \isavar{R}{\isasymrbrakk}\ {\isasymLongrightarrow}\ \isavar{{\isasymGamma}}\ {\isasymVdash}\ \isaconst{gzTIF}\ \isavar{F}\ \isavar{od}\ \isavar{lt}}%
}%
\SNIP{SIGA-Paper-Statements:thm:sgc-B87-lit-T-0}{%
\isakeywordONE{thm}\isamarkupfalse%
\ sgc{\isacharunderscore}{\kern0pt}B{\isadigit{8}}{\isadigit{7}}{\isacharunderscore}{\kern0pt}lit{\isacharunderscore}{\kern0pt}T%
\isanewline%
}%
\SNIP{SIGA-Paper-Statements:thm:sgc-B87-lit-T-1}{%
\isa{{\isasymemptyset}\ {\isasymturnstile}\ \isaconst{trmWF}\ \isaconst{trmNatD}\ {\isacharparenleft}{\kern0pt}\isaconst{oOpCK}\ \isavar{k}{\isacharparenright}{\kern0pt}\ {\isasymLongrightarrow}\ {\isasymemptyset}\ {\isasymturnstile}\ \isaconst{sgcLit}\ \isavar{k}}%
}%
\SNIP{SIGA-Paper-Statements:thm:sgc-B87-uni-T-0}{%
\isakeywordONE{thm}\isamarkupfalse%
\ sgc{\isacharunderscore}{\kern0pt}B{\isadigit{8}}{\isadigit{7}}{\isacharunderscore}{\kern0pt}uni{\isacharunderscore}{\kern0pt}T%
\isanewline%
}%
\SNIP{SIGA-Paper-Statements:thm:sgc-B87-uni-T-1}{%
\isa{{\isasymemptyset}\ {\isasymturnstile}\ \isaconst{trmWF}\ \isaconst{trmNatD}\ \isaconst{oOpC}\ {\isasymLongrightarrow}\ {\isasymemptyset}\ {\isasymturnstile}\ \isaconst{sgcUni}}%
}%
\SNIP{SIGA-Paper-Statements:context:rga+54-0}{%
\isakeywordONE{context}\isamarkupfalse%
\ rga%
}%
\SNIP{SIGA-Paper-Statements:thm:gz-prog-stepR-0}{%
\isakeywordONE{thm}\isamarkupfalse%
\ gz{\isacharunderscore}{\kern0pt}prog{\isacharunderscore}{\kern0pt}stepR%
\isanewline%
}%
\SNIP{SIGA-Paper-Statements:thm:gz-prog-stepR-1}{%
\isa{{\isasymlbrakk}\isaconst{Syntax{\isacharunderscore}{\kern0pt}Term{\isachardot}{\kern0pt}closed}\ \isavar{F}{\isacharsemicolon}{\kern0pt}\ \isaconst{Syntax{\isacharunderscore}{\kern0pt}Term{\isachardot}{\kern0pt}closed}\ \isavar{od}{\isacharsemicolon}{\kern0pt}\ \isaconst{Syntax{\isacharunderscore}{\kern0pt}Term{\isachardot}{\kern0pt}closed}\ \isavar{lt}{\isacharsemicolon}{\kern0pt}\ \isaconst{Syntax{\isacharunderscore}{\kern0pt}Term{\isachardot}{\kern0pt}closed}\ \isavar{R}{\isacharsemicolon}{\kern0pt}\ \isaconst{wft}\ \isavar{F}{\isacharsemicolon}{\kern0pt}\ \isaconst{wft}\ \isavar{od}{\isacharsemicolon}{\kern0pt}\ \isaconst{wft}\ \isavar{lt}{\isacharsemicolon}{\kern0pt}\ \isaconst{wft}\ \isavar{R}{\isacharsemicolon}{\kern0pt}\ \isaconst{wfc}\ \isavar{{\isasymDelta}}{\isacharsemicolon}{\kern0pt}\ \isavar{{\isasymDelta}}\ {\isasymturnstile}\ \isavar{z}\ \isactrlbold N{\isacharsemicolon}{\kern0pt}\ \isavar{{\isasymDelta}}\ {\isasymturnstile}\ \isactrlbold A\ \isactrlbold {\isasymcdot}\ {\isacharparenleft}{\kern0pt}\isactrlbold {\isasymlambda}{\isacharparenleft}{\kern0pt}\isactrlbold {\isasymnot}\isavar{R}\ \isactrlbold {\isasymcdot}\ \isactrlbold v\isactrlsub {\isadigit{0}}\ \isactrlbold {\isasymcdot}\ {\isacharparenleft}{\kern0pt}{\isasymupharpoonleft}\isavar{z}{\isacharparenright}{\kern0pt}\ \isactrlbold {\isasymor}\ \isaconst{gzM}\ \isavar{F}\ \isavar{od}\ \isavar{lt}\ \isactrlbold v\isactrlsub {\isadigit{0}}{\isacharparenright}{\kern0pt}{\isacharparenright}{\kern0pt}{\isacharsemicolon}{\kern0pt}\ \isavar{{\isasymDelta}}\ {\isasymturnstile}\ \isactrlbold A\ \isactrlbold {\isasymcdot}\ {\isacharparenleft}{\kern0pt}\isactrlbold {\isasymlambda}{\isacharparenleft}{\kern0pt}\isavar{od}\ \isactrlbold {\isasymcdot}\ \isactrlbold v\isactrlsub {\isadigit{0}}\ \isactrlbold N{\isacharparenright}{\kern0pt}{\isacharparenright}{\kern0pt}{\isacharsemicolon}{\kern0pt}\ \isavar{{\isasymDelta}}\ {\isasymturnstile}\ \isaconst{gzCmpR}\ \isavar{R}\ \isavar{lt}{\isacharsemicolon}{\kern0pt}\ \isavar{{\isasymDelta}}\ {\isasymturnstile}\ \isaconst{gzItTF}\ \isavar{F}{\isasymrbrakk}\ {\isasymLongrightarrow}\ \isavar{{\isasymDelta}}\ {\isasymturnstile}\ \isaconst{gzM}\ \isavar{F}\ \isavar{od}\ \isavar{lt}\ \isavar{z}}%
}%
\SNIP{SIGA-Paper-Statements:thm:gzA-con-of-GTI-hyp-0}{%
\isakeywordONE{thm}\isamarkupfalse%
\ gzA{\isacharunderscore}{\kern0pt}con{\isacharunderscore}{\kern0pt}of{\isacharunderscore}{\kern0pt}GTI{\isacharunderscore}{\kern0pt}hyp%
\isanewline%
}%
\SNIP{SIGA-Paper-Statements:thm:gzA-con-of-GTI-hyp-1}{%
\isa{{\isasymlbrakk}\isaconst{gzKit}\ \isavar{Chk}\ \isavar{Fr}\ \isavar{Af}\ \isavar{bad}{\isacharsemicolon}{\kern0pt}\ {\isasymemptyset}\ {\isasymturnstile}\ \isaconst{gzSafeF}\ \isavar{Chk}\ \isavar{Fr}\ \isavar{bad}{\isacharsemicolon}{\kern0pt}\ \isaconst{GRedA}\ \isavar{Chk}\ \isavar{Fr}\ \isavar{Af}\ \isavar{r}\ \isavar{od}\ \isavar{lt}{\isacharsemicolon}{\kern0pt}\ \isaconst{gzIterA}\ \isavar{Fr}\ \isavar{F}\ \isavar{r}{\isasymrbrakk}\ {\isasymLongrightarrow}\ \isaconst{gzTIF}\ \isavar{F}\ \isavar{od}\ \isavar{lt}\ {\isasymtriangleright}\ {\isasymemptyset}\ {\isasymturnstile}\ \isaconst{ConOf}\ \isavar{Chk}\ \isavar{bad}}%
}%
\SNIP{SIGA-Paper-Statements:thm:sgc-lit-of-T-0}{%
\isakeywordONE{thm}\isamarkupfalse%
\ sgc{\isacharunderscore}{\kern0pt}lit{\isacharunderscore}{\kern0pt}of{\isacharunderscore}{\kern0pt}T%
\isanewline%
}%
\SNIP{SIGA-Paper-Statements:thm:sgc-lit-of-T-1}{%
\isa{{\isasymlbrakk}\isaconst{wfc}\ \isavar{{\isasymGamma}}{\isacharsemicolon}{\kern0pt}\ \isavar{{\isasymGamma}}\ {\isasymturnstile}\ \isaconst{sgcT}\ \isavar{k}{\isasymrbrakk}\ {\isasymLongrightarrow}\ \isavar{{\isasymGamma}}\ {\isasymturnstile}\ \isaconst{sgcLit}\ \isavar{k}}%
}%
\SNIP{SIGA-Paper-Statements:thm:sgv-omv-trmWF-natD-wf-0}{%
\isakeywordONE{thm}\isamarkupfalse%
\ sgv{\isacharunderscore}{\kern0pt}omv{\isacharunderscore}{\kern0pt}trmWF{\isacharunderscore}{\kern0pt}natD{\isacharunderscore}{\kern0pt}wf%
\isanewline%
}%
\SNIP{SIGA-Paper-Statements:thm:sgv-omv-trmWF-natD-wf-1}{%
\isa{{\isasymlbrakk}\isaconst{Syntax{\isacharunderscore}{\kern0pt}Term{\isachardot}{\kern0pt}closed}\ \isavar{R}{\isacharsemicolon}{\kern0pt}\ \isaconst{omv}\ {\isacharparenleft}{\kern0pt}\isaconst{trmWF}\ \isaconst{trmNatD}\ \isavar{R}{\isacharparenright}{\kern0pt}\ {\isasymlbrace}\isaconst{True}{\isasymrbrace}{\isasymrbrakk}\ {\isasymLongrightarrow}\ \isaconst{wf{\isacharunderscore}{\kern0pt}on}\ \isactrlbold {\isasymnat}\ {\isacharparenleft}{\kern0pt}\isaconst{accRelN}\ \isavar{R}{\isacharparenright}{\kern0pt}}%
}%
\SNIP{SIGA-Paper-Statements:thm:oOp-bh-bridge-0}{%
\isakeywordONE{thm}\isamarkupfalse%
\ oOp{\isacharunderscore}{\kern0pt}bh{\isacharunderscore}{\kern0pt}bridge%
\isanewline%
}%
\SNIP{SIGA-Paper-Statements:thm:oOp-bh-bridge-1}{%
\isa{{\isacharparenleft}{\kern0pt}{\isacharparenleft}{\kern0pt}\isaconst{bh{\isacharunderscore}{\kern0pt}code}\ \isavar{a}{\isacharcomma}{\kern0pt}\ \isaconst{bh{\isacharunderscore}{\kern0pt}code}\ \isavar{b}{\isacharparenright}{\kern0pt}\ {\isasymin}\ \isaconst{accRelO}\ \isaconst{oOp}{\isacharparenright}{\kern0pt}\ {\isacharequal}{\kern0pt}\ {\isacharparenleft}{\kern0pt}{\isacharparenleft}{\kern0pt}\isaconst{bh{\isacharunderscore}{\kern0pt}code}\ \isavar{a}{\isacharcomma}{\kern0pt}\ \isaconst{bh{\isacharunderscore}{\kern0pt}code}\ \isavar{b}{\isacharparenright}{\kern0pt}\ {\isasymin}\ \isaconst{accRelO}\ \isaconst{bOp}{\isacharparenright}{\kern0pt}\isasep\isanewline
}%
\SNIP{SIGA-Paper-Statements:thm:oOp-bh-bridge-2}{%
{\isacharparenleft}{\kern0pt}{\isacharparenleft}{\kern0pt}\isaconst{bh{\isacharunderscore}{\kern0pt}code}\ \isavar{a}{\isacharcomma}{\kern0pt}\ \isaconst{bh{\isacharunderscore}{\kern0pt}code}\ \isavar{b}{\isacharparenright}{\kern0pt}\ {\isasymin}\ \isaconst{accRelO}\ \isaconst{oOpC}{\isacharparenright}{\kern0pt}\ {\isacharequal}{\kern0pt}\ {\isacharparenleft}{\kern0pt}{\isacharparenleft}{\kern0pt}\isaconst{bh{\isacharunderscore}{\kern0pt}code}\ \isavar{a}{\isacharcomma}{\kern0pt}\ \isaconst{bh{\isacharunderscore}{\kern0pt}code}\ \isavar{b}{\isacharparenright}{\kern0pt}\ {\isasymin}\ \isaconst{accRelO}\ \isaconst{bOp}\ {\isasymand}\ \isaconst{bh{\isacharunderscore}{\kern0pt}cnt}\ \isavar{a}\ {\isasymand}\ \isaconst{bh{\isacharunderscore}{\kern0pt}cnt}\ \isavar{b}{\isacharparenright}{\kern0pt}\isasep\isanewline
}%
\SNIP{SIGA-Paper-Statements:thm:oOp-bh-bridge-3}{%
{\isacharparenleft}{\kern0pt}{\isacharparenleft}{\kern0pt}\isaconst{bh{\isacharunderscore}{\kern0pt}code}\ \isavar{a}{\isacharcomma}{\kern0pt}\ \isaconst{bh{\isacharunderscore}{\kern0pt}code}\ \isavar{b}{\isacharparenright}{\kern0pt}\ {\isasymin}\ \isaconst{accRelO}\ {\isacharparenleft}{\kern0pt}\isaconst{oOpK}\ {\isadigit{1}}{\isacharparenright}{\kern0pt}{\isacharparenright}{\kern0pt}\ {\isacharequal}{\kern0pt}\ {\isacharparenleft}{\kern0pt}{\isacharparenleft}{\kern0pt}\isaconst{bh{\isacharunderscore}{\kern0pt}code}\ \isavar{a}{\isacharcomma}{\kern0pt}\ \isaconst{bh{\isacharunderscore}{\kern0pt}code}\ \isavar{b}{\isacharparenright}{\kern0pt}\ {\isasymin}\ \isaconst{accRelO}\ \isaconst{bOp}{\isacharparenright}{\kern0pt}}%
}%
\SNIP{SIGA-Paper-Statements:thm:accRelO-bOpC-0}{%
\isakeywordONE{thm}\isamarkupfalse%
\ accRelO{\isacharunderscore}{\kern0pt}bOpC%
\isanewline%
}%
\SNIP{SIGA-Paper-Statements:thm:accRelO-bOpC-1}{%
\isa{{\isacharparenleft}{\kern0pt}{\isacharparenleft}{\kern0pt}\isavar{y}{\isacharcomma}{\kern0pt}\ \isavar{x}{\isacharparenright}{\kern0pt}\ {\isasymin}\ \isaconst{accRelO}\ \isaconst{bOpC}{\isacharparenright}{\kern0pt}\ {\isacharequal}{\kern0pt}\ {\isacharparenleft}{\kern0pt}{\isacharparenleft}{\kern0pt}\isaconst{bhVh}\ \isavar{y}\ {\isasymand}\ \isaconst{bhVh}\ \isavar{x}\ {\isasymand}\ \isaconst{bhLh}\ \isavar{y}\ \isavar{x}{\isacharparenright}{\kern0pt}\ {\isasymand}\ \isaconst{bhCnth}\ \isavar{y}\ {\isasymand}\ \isaconst{bhCnth}\ \isavar{x}{\isacharparenright}{\kern0pt}}%
}%
\SNIP{SIGA-Paper-Statements:thm:accRelO-oOp-0}{%
\isakeywordONE{thm}\isamarkupfalse%
\ accRelO{\isacharunderscore}{\kern0pt}oOp%
\isanewline%
}%
\SNIP{SIGA-Paper-Statements:thm:accRelO-oOp-1}{%
\isa{\isaconst{accRelO}\ \isaconst{oOp}\ {\isacharequal}{\kern0pt}\ \isaconst{inv{\isacharunderscore}{\kern0pt}image}\ {\isacharbraceleft}{\kern0pt}{\isacharparenleft}{\kern0pt}\isabound{a}{\isacharcomma}{\kern0pt}\ \isabound{b}{\isacharparenright}{\kern0pt}{\isachardot}{\kern0pt}\ \isaconst{ot{\isacharunderscore}{\kern0pt}valid}\ \isabound{a}\ {\isasymand}\ \isaconst{ot{\isacharunderscore}{\kern0pt}valid}\ \isabound{b}\ {\isasymand}\ \isaconst{ot{\isacharunderscore}{\kern0pt}lt}\ \isabound{a}\ \isabound{b}{\isacharbraceright}{\kern0pt}\ \isaconst{ot{\isacharunderscore}{\kern0pt}dec}\isasep\isanewline
}%
\SNIP{SIGA-Paper-Statements:thm:accRelO-oOp-2}{%
\isaconst{accRelO}\ \isaconst{oOpC}\ {\isacharequal}{\kern0pt}\ \isaconst{inv{\isacharunderscore}{\kern0pt}image}\ {\isacharbraceleft}{\kern0pt}{\isacharparenleft}{\kern0pt}\isabound{a}{\isacharcomma}{\kern0pt}\ \isabound{b}{\isacharparenright}{\kern0pt}{\isachardot}{\kern0pt}\ \isaconst{ot{\isacharunderscore}{\kern0pt}valid}\ \isabound{a}\ {\isasymand}\ \isaconst{ot{\isacharunderscore}{\kern0pt}valid}\ \isabound{b}\ {\isasymand}\ \isaconst{ot{\isacharunderscore}{\kern0pt}cnt}\ \isabound{a}\ {\isasymand}\ \isaconst{ot{\isacharunderscore}{\kern0pt}cnt}\ \isabound{b}\ {\isasymand}\ \isaconst{ot{\isacharunderscore}{\kern0pt}lt}\ \isabound{a}\ \isabound{b}{\isacharbraceright}{\kern0pt}\ \isaconst{ot{\isacharunderscore}{\kern0pt}dec}\isasep\isanewline
}%
\SNIP{SIGA-Paper-Statements:thm:accRelO-oOp-3}{%
\isaconst{accRelO}\ {\isacharparenleft}{\kern0pt}\isaconst{oOpK}\ \isavar{k}{\isacharparenright}{\kern0pt}\ {\isacharequal}{\kern0pt}\ \isaconst{inv{\isacharunderscore}{\kern0pt}image}\ {\isacharbraceleft}{\kern0pt}{\isacharparenleft}{\kern0pt}\isabound{a}{\isacharcomma}{\kern0pt}\ \isabound{b}{\isacharparenright}{\kern0pt}{\isachardot}{\kern0pt}\ \isaconst{ot{\isacharunderscore}{\kern0pt}valid}\ \isabound{a}\ {\isasymand}\ \isaconst{ot{\isacharunderscore}{\kern0pt}valid}\ \isabound{b}\ {\isasymand}\ \isaconst{ot{\isacharunderscore}{\kern0pt}lvb}\ \isavar{k}\ \isabound{a}\ {\isasymand}\ \isaconst{ot{\isacharunderscore}{\kern0pt}lvb}\ \isavar{k}\ \isabound{b}\ {\isasymand}\ \isaconst{ot{\isacharunderscore}{\kern0pt}lt}\ \isabound{a}\ \isabound{b}{\isacharbraceright}{\kern0pt}\ \isaconst{ot{\isacharunderscore}{\kern0pt}dec}\isasep\isanewline
}%
\SNIP{SIGA-Paper-Statements:thm:accRelO-oOp-4}{%
\isaconst{accRelO}\ {\isacharparenleft}{\kern0pt}\isaconst{oOpCK}\ \isavar{k}{\isacharparenright}{\kern0pt}\ {\isacharequal}{\kern0pt}\ \isaconst{inv{\isacharunderscore}{\kern0pt}image}\ {\isacharbraceleft}{\kern0pt}{\isacharparenleft}{\kern0pt}\isabound{a}{\isacharcomma}{\kern0pt}\ \isabound{b}{\isacharparenright}{\kern0pt}{\isachardot}{\kern0pt}\ \isaconst{ot{\isacharunderscore}{\kern0pt}valid}\ \isabound{a}\ {\isasymand}\ \isaconst{ot{\isacharunderscore}{\kern0pt}valid}\ \isabound{b}\ {\isasymand}\ \isaconst{ot{\isacharunderscore}{\kern0pt}cnt}\ \isabound{a}\ {\isasymand}\ \isaconst{ot{\isacharunderscore}{\kern0pt}cnt}\ \isabound{b}\ {\isasymand}\ \isaconst{ot{\isacharunderscore}{\kern0pt}lvb}\ \isavar{k}\ \isabound{a}\ {\isasymand}\ \isaconst{ot{\isacharunderscore}{\kern0pt}lvb}\ \isavar{k}\ \isabound{b}\ {\isasymand}\ \isaconst{ot{\isacharunderscore}{\kern0pt}lt}\ \isabound{a}\ \isabound{b}{\isacharbraceright}{\kern0pt}\ \isaconst{ot{\isacharunderscore}{\kern0pt}dec}}%
}%
\SNIP{SIGA-Paper-Statements:thm:accRelN-oOp-eq-0}{%
\isakeywordONE{thm}\isamarkupfalse%
\ accRelN{\isacharunderscore}{\kern0pt}oOp{\isacharunderscore}{\kern0pt}eq%
\isanewline%
}%
\SNIP{SIGA-Paper-Statements:thm:accRelN-oOp-eq-1}{%
\isa{\isaconst{accRelN}\ \isaconst{oOp}\ {\isacharequal}{\kern0pt}\ \isaconst{accRelO}\ \isaconst{oOp}\isasep\isanewline
}%
\SNIP{SIGA-Paper-Statements:thm:accRelN-oOp-eq-2}{%
\isaconst{accRelN}\ \isaconst{oOpC}\ {\isacharequal}{\kern0pt}\ \isaconst{accRelO}\ \isaconst{oOpC}\isasep\isanewline
}%
\SNIP{SIGA-Paper-Statements:thm:accRelN-oOp-eq-3}{%
\isaconst{accRelN}\ {\isacharparenleft}{\kern0pt}\isaconst{oOpK}\ \isavar{k}{\isacharparenright}{\kern0pt}\ {\isacharequal}{\kern0pt}\ \isaconst{accRelO}\ {\isacharparenleft}{\kern0pt}\isaconst{oOpK}\ \isavar{k}{\isacharparenright}{\kern0pt}\isasep\isanewline
}%
\SNIP{SIGA-Paper-Statements:thm:accRelN-oOp-eq-4}{%
\isaconst{accRelN}\ {\isacharparenleft}{\kern0pt}\isaconst{oOpCK}\ \isavar{k}{\isacharparenright}{\kern0pt}\ {\isacharequal}{\kern0pt}\ \isaconst{accRelO}\ {\isacharparenleft}{\kern0pt}\isaconst{oOpCK}\ \isavar{k}{\isacharparenright}{\kern0pt}}%
}%
\SNIP{SIGA-Paper-Statements:context:sgf-hostv+2-0}{%
\isakeywordONE{context}\isamarkupfalse%
\ sgf{\isacharunderscore}{\kern0pt}hostv%
}%
\SNIP{SIGA-Paper-Statements:thm:sgq-wf-of-acc-all-0}{%
\isakeywordONE{thm}\isamarkupfalse%
\ sgq{\isacharunderscore}{\kern0pt}wf{\isacharunderscore}{\kern0pt}of{\isacharunderscore}{\kern0pt}acc{\isacharunderscore}{\kern0pt}all%
\isanewline%
}%
\SNIP{SIGA-Paper-Statements:thm:sgq-wf-of-acc-all-1}{%
\isa{{\isasymemptyset}\ {\isasymturnstile}\ \isactrlbold A\ \isactrlbold {\isasymcdot}\ {\isacharparenleft}{\kern0pt}\isactrlbold {\isasymlambda}\isaconst{sri{\isacharunderscore}{\kern0pt}acc}\ {\isacharparenleft}{\kern0pt}\isafree{sR}\ \isavar{r}{\isacharparenright}{\kern0pt}\ \isactrlbold {\isasymcdot}\ \isactrlbold v\isactrlsub {\isadigit{0}}{\isacharparenright}{\kern0pt}\ {\isasymLongrightarrow}\ \isaconst{wf{\isacharunderscore}{\kern0pt}on}\ \isactrlbold {\isasymnat}\ {\isacharbraceleft}{\kern0pt}{\isacharparenleft}{\kern0pt}\isabound{x}{\isacharcomma}{\kern0pt}\ \isabound{y}{\isacharparenright}{\kern0pt}{\isachardot}{\kern0pt}\ \isafree{slt}\ \isavar{r}\ \isabound{x}\ \isabound{y}{\isacharbraceright}{\kern0pt}}%
}%
\SNIP{SIGA-Paper-Statements:context:sri-sound+5-0}{%
\isakeywordONE{context}\isamarkupfalse%
\ sri{\isacharunderscore}{\kern0pt}sound%
}%
\SNIP{SIGA-Paper-Statements:thm:sri-base-omega-true-0}{%
\isakeywordONE{thm}\isamarkupfalse%
\ sri{\isacharunderscore}{\kern0pt}base{\isacharunderscore}{\kern0pt}omega{\isacharunderscore}{\kern0pt}true%
\isanewline%
}%
\SNIP{SIGA-Paper-Statements:thm:sri-base-omega-true-1}{%
\isa{{\isasymlbrakk}{\isasymemptyset}\ {\isasymturnstile}\ \isavar{c}{\isacharsemicolon}{\kern0pt}\ \isaconst{wft}\ \isavar{c}{\isasymrbrakk}\ {\isasymLongrightarrow}\ \isaconst{omv}\ \isavar{c}\ {\isasymlbrace}\isaconst{True}{\isasymrbrace}}%
}%
\SNIP{SIGA-Paper-Statements:context:sri-sound+6-0}{%
\isakeywordONE{context}\isamarkupfalse%
\ sri{\isacharunderscore}{\kern0pt}sound%
}%
\SNIP{SIGA-Paper-Statements:thm:sri-consistent+1-0}{%
\isakeywordONE{thm}\isamarkupfalse%
\ sri{\isacharunderscore}{\kern0pt}consistent%
\isanewline%
}%
\SNIP{SIGA-Paper-Statements:thm:sri-consistent+1-1}{%
\isa{\isaconst{sri{\isacharunderscore}{\kern0pt}sound}\ \isavar{slt}\ \isavar{sR}\ \isavar{E}\ \isavar{ar}\ \isavar{lv}\ \isavar{ante}\ \isavar{X}\ {\isasymLongrightarrow}\ {\isasymnot}\ \isaconst{prf{\isacharunderscore}{\kern0pt}derives{\isachardot}{\kern0pt}entails}\ {\isacharparenleft}{\kern0pt}\isaconst{sri{\isacharunderscore}{\kern0pt}host{\isachardot}{\kern0pt}sri{\isacharunderscore}{\kern0pt}derives}\ \isavar{E}\ \isavar{ar}\ \isavar{ante}\ \isavar{X}\ {\isacharparenleft}{\kern0pt}{\isasymlambda}{\isacharunderscore}{\kern0pt}\ {\isacharunderscore}{\kern0pt}{\isachardot}{\kern0pt}\ {\isacharbrackleft}{\kern0pt}{\isacharbrackright}{\kern0pt}{\isacharparenright}{\kern0pt}{\isacharparenright}{\kern0pt}\ {\isasymemptyset}\ {\isacharparenleft}{\kern0pt}\isactrlbold {\isadigit{0}}\ \isactrlbold {\isacharequal}{\kern0pt}\ \isactrlbold n{\isadigit{1}}{\isacharparenright}{\kern0pt}}%
}%
\SNIP{SIGA-Paper-Statements:thm:sri-provable-true+1-0}{%
\isakeywordONE{thm}\isamarkupfalse%
\ sri{\isacharunderscore}{\kern0pt}provable{\isacharunderscore}{\kern0pt}true%
\isanewline%
}%
\SNIP{SIGA-Paper-Statements:thm:sri-provable-true+1-1}{%
\isa{{\isasymlbrakk}\isaconst{sri{\isacharunderscore}{\kern0pt}sound}\ \isavar{slt}\ \isavar{sR}\ \isavar{E}\ \isavar{ar}\ \isavar{lv}\ \isavar{ante}\ \isavar{X}{\isacharsemicolon}{\kern0pt}\ \isaconst{prf{\isacharunderscore}{\kern0pt}derives{\isachardot}{\kern0pt}entails}\ {\isacharparenleft}{\kern0pt}\isaconst{sri{\isacharunderscore}{\kern0pt}host{\isachardot}{\kern0pt}sri{\isacharunderscore}{\kern0pt}derives}\ \isavar{E}\ \isavar{ar}\ \isavar{ante}\ \isavar{X}\ {\isacharparenleft}{\kern0pt}{\isasymlambda}{\isacharunderscore}{\kern0pt}\ {\isacharunderscore}{\kern0pt}{\isachardot}{\kern0pt}\ {\isacharbrackleft}{\kern0pt}{\isacharbrackright}{\kern0pt}{\isacharparenright}{\kern0pt}{\isacharparenright}{\kern0pt}\ {\isasymemptyset}\ \isavar{c}{\isasymrbrakk}\ {\isasymLongrightarrow}\ {\isasymexists}\isabound{s}{\isachardot}{\kern0pt}\ \isaconst{sri{\isacharunderscore}{\kern0pt}host{\isachardot}{\kern0pt}rko}\ \isavar{E}\ \isavar{ar}\ \isavar{lv}\ \isavar{ante}\ \isavar{X}\ {\isacharparenleft}{\kern0pt}{\isasymlambda}{\isacharunderscore}{\kern0pt}\ {\isacharunderscore}{\kern0pt}{\isachardot}{\kern0pt}\ {\isacharbrackleft}{\kern0pt}{\isacharbrackright}{\kern0pt}{\isacharparenright}{\kern0pt}\ {\isacharparenleft}{\kern0pt}\isaconst{sri{\isacharunderscore}{\kern0pt}host{\isachardot}{\kern0pt}sri{\isacharunderscore}{\kern0pt}L}\ \isavar{slt}\ \isavar{E}\ \isavar{ar}\ \isavar{lv}\ \isavar{ante}\ \isavar{X}\ {\isacharparenleft}{\kern0pt}{\isasymlambda}{\isacharunderscore}{\kern0pt}\ {\isacharunderscore}{\kern0pt}{\isachardot}{\kern0pt}\ {\isacharbrackleft}{\kern0pt}{\isacharbrackright}{\kern0pt}{\isacharparenright}{\kern0pt}{\isacharparenright}{\kern0pt}\ {\isacharparenleft}{\kern0pt}{\isasymlambda}{\isacharunderscore}{\kern0pt}{\isachardot}{\kern0pt}\ \isaconst{True}{\isacharparenright}{\kern0pt}\ \isabound{s}\ \isavar{c}\ {\isasymlbrace}\isaconst{True}{\isasymrbrace}}%
}%
\SNIP{SIGA-Paper-Statements:thm:sgm-halting-undecided-re+1-0}{%
\isakeywordONE{thm}\isamarkupfalse%
\ sgm{\isacharunderscore}{\kern0pt}halting{\isacharunderscore}{\kern0pt}undecided{\isacharunderscore}{\kern0pt}re%
\isanewline%
}%
\SNIP{SIGA-Paper-Statements:thm:sgm-halting-undecided-re+1-1}{%
\isa{{\isasymlbrakk}\isaconst{sri{\isacharunderscore}{\kern0pt}sound}\ \isavar{slt}\ \isavar{sR}\ \isavar{E}\ \isavar{ar}\ \isavar{lv}\ \isavar{ante}\ \isavar{X}{\isacharsemicolon}{\kern0pt}\ \isaconst{renp}\ {\isacharparenleft}{\kern0pt}{\isasymlambda}\isabound{x}{\isachardot}{\kern0pt}\ \isaconst{prf{\isacharunderscore}{\kern0pt}derives{\isachardot}{\kern0pt}entails}\ {\isacharparenleft}{\kern0pt}\isaconst{sri{\isacharunderscore}{\kern0pt}host{\isachardot}{\kern0pt}sri{\isacharunderscore}{\kern0pt}derives}\ \isavar{E}\ \isavar{ar}\ \isavar{ante}\ \isavar{X}\ {\isacharparenleft}{\kern0pt}{\isasymlambda}{\isacharunderscore}{\kern0pt}\ {\isacharunderscore}{\kern0pt}{\isachardot}{\kern0pt}\ {\isacharbrackleft}{\kern0pt}{\isacharbrackright}{\kern0pt}{\isacharparenright}{\kern0pt}{\isacharparenright}{\kern0pt}\ {\isasymemptyset}\ {\isacharparenleft}{\kern0pt}\isaconst{ouniv}\ \isabound{x}{\isacharparenright}{\kern0pt}{\isacharparenright}{\kern0pt}{\isasymrbrakk}\ {\isasymLongrightarrow}\ {\isasymexists}\isabound{x}{\isachardot}{\kern0pt}\ \isabound{x}\ {\isasymin}\ {\isacharminus}{\kern0pt}\ \isaconst{diagK}\ {\isasymand}\ {\isasymnot}\ \isaconst{prf{\isacharunderscore}{\kern0pt}derives{\isachardot}{\kern0pt}entails}\ {\isacharparenleft}{\kern0pt}\isaconst{sri{\isacharunderscore}{\kern0pt}host{\isachardot}{\kern0pt}sri{\isacharunderscore}{\kern0pt}derives}\ \isavar{E}\ \isavar{ar}\ \isavar{ante}\ \isavar{X}\ {\isacharparenleft}{\kern0pt}{\isasymlambda}{\isacharunderscore}{\kern0pt}\ {\isacharunderscore}{\kern0pt}{\isachardot}{\kern0pt}\ {\isacharbrackleft}{\kern0pt}{\isacharbrackright}{\kern0pt}{\isacharparenright}{\kern0pt}{\isacharparenright}{\kern0pt}\ {\isasymemptyset}\ {\isacharparenleft}{\kern0pt}\isactrlbold A\ \isactrlbold {\isasymcdot}\ \isaconst{ofam}\ \isabound{x}{\isacharparenright}{\kern0pt}\ {\isasymand}\ {\isasymnot}\ \isaconst{prf{\isacharunderscore}{\kern0pt}derives{\isachardot}{\kern0pt}entails}\ {\isacharparenleft}{\kern0pt}\isaconst{sri{\isacharunderscore}{\kern0pt}host{\isachardot}{\kern0pt}sri{\isacharunderscore}{\kern0pt}derives}\ \isavar{E}\ \isavar{ar}\ \isavar{ante}\ \isavar{X}\ {\isacharparenleft}{\kern0pt}{\isasymlambda}{\isacharunderscore}{\kern0pt}\ {\isacharunderscore}{\kern0pt}{\isachardot}{\kern0pt}\ {\isacharbrackleft}{\kern0pt}{\isacharbrackright}{\kern0pt}{\isacharparenright}{\kern0pt}{\isacharparenright}{\kern0pt}\ {\isasymemptyset}\ {\isacharparenleft}{\kern0pt}\isactrlbold {\isasymnot}\isactrlbold A\ \isactrlbold {\isasymcdot}\ \isaconst{ofam}\ \isabound{x}{\isacharparenright}{\kern0pt}}%
}%
\SNIP{SIGA-Paper-Statements:thm:sgm-no-biv-re+1-0}{%
\isakeywordONE{thm}\isamarkupfalse%
\ sgm{\isacharunderscore}{\kern0pt}no{\isacharunderscore}{\kern0pt}biv{\isacharunderscore}{\kern0pt}re%
\isanewline%
}%
\SNIP{SIGA-Paper-Statements:thm:sgm-no-biv-re+1-1}{%
\isa{{\isasymlbrakk}\isaconst{sri{\isacharunderscore}{\kern0pt}sound}\ \isavar{slt}\ \isavar{sR}\ \isavar{E}\ \isavar{ar}\ \isavar{lv}\ \isavar{ante}\ \isavar{X}{\isacharsemicolon}{\kern0pt}\ \isaconst{renp}\ {\isacharparenleft}{\kern0pt}{\isasymlambda}\isabound{x}{\isachardot}{\kern0pt}\ \isaconst{prf{\isacharunderscore}{\kern0pt}derives{\isachardot}{\kern0pt}entails}\ {\isacharparenleft}{\kern0pt}\isaconst{sri{\isacharunderscore}{\kern0pt}host{\isachardot}{\kern0pt}sri{\isacharunderscore}{\kern0pt}derives}\ \isavar{E}\ \isavar{ar}\ \isavar{ante}\ \isavar{X}\ {\isacharparenleft}{\kern0pt}{\isasymlambda}{\isacharunderscore}{\kern0pt}\ {\isacharunderscore}{\kern0pt}{\isachardot}{\kern0pt}\ {\isacharbrackleft}{\kern0pt}{\isacharbrackright}{\kern0pt}{\isacharparenright}{\kern0pt}{\isacharparenright}{\kern0pt}\ {\isasymemptyset}\ {\isacharparenleft}{\kern0pt}\isaconst{ouniv}\ \isabound{x}{\isacharparenright}{\kern0pt}{\isacharparenright}{\kern0pt}{\isasymrbrakk}\ {\isasymLongrightarrow}\ {\isasymexists}\isabound{x}{\isachardot}{\kern0pt}\ \isabound{x}\ {\isasymin}\ {\isacharminus}{\kern0pt}\ \isaconst{diagK}\ {\isasymand}\ {\isasymnot}\ \isaconst{prf{\isacharunderscore}{\kern0pt}derives{\isachardot}{\kern0pt}entails}\ {\isacharparenleft}{\kern0pt}\isaconst{sri{\isacharunderscore}{\kern0pt}host{\isachardot}{\kern0pt}sri{\isacharunderscore}{\kern0pt}derives}\ \isavar{E}\ \isavar{ar}\ \isavar{ante}\ \isavar{X}\ {\isacharparenleft}{\kern0pt}{\isasymlambda}{\isacharunderscore}{\kern0pt}\ {\isacharunderscore}{\kern0pt}{\isachardot}{\kern0pt}\ {\isacharbrackleft}{\kern0pt}{\isacharbrackright}{\kern0pt}{\isacharparenright}{\kern0pt}{\isacharparenright}{\kern0pt}\ {\isasymemptyset}\ {\isacharparenleft}{\kern0pt}\isactrlbold A\ \isactrlbold {\isasymcdot}\ \isaconst{ofam}\ \isabound{x}\ \isactrlbold B{\isacharparenright}{\kern0pt}}%
}%
\SNIP{SIGA-Paper-Statements:thm:sgm-ati-not-admissible-re+1-0}{%
\isakeywordONE{thm}\isamarkupfalse%
\ sgm{\isacharunderscore}{\kern0pt}ati{\isacharunderscore}{\kern0pt}not{\isacharunderscore}{\kern0pt}admissible{\isacharunderscore}{\kern0pt}re%
\isanewline%
}%
\SNIP{SIGA-Paper-Statements:thm:sgm-ati-not-admissible-re+1-1}{%
\isa{{\isasymlbrakk}\isaconst{sri{\isacharunderscore}{\kern0pt}sound}\ \isavar{slt}\ \isavar{sR}\ \isavar{E}\ \isavar{ar}\ \isavar{lv}\ \isavar{ante}\ \isavar{X}{\isacharsemicolon}{\kern0pt}\ \isaconst{renp}\ {\isacharparenleft}{\kern0pt}{\isasymlambda}\isabound{x}{\isachardot}{\kern0pt}\ \isaconst{prf{\isacharunderscore}{\kern0pt}derives{\isachardot}{\kern0pt}entails}\ {\isacharparenleft}{\kern0pt}\isaconst{sri{\isacharunderscore}{\kern0pt}host{\isachardot}{\kern0pt}sri{\isacharunderscore}{\kern0pt}derives}\ \isavar{E}\ \isavar{ar}\ \isavar{ante}\ \isavar{X}\ {\isacharparenleft}{\kern0pt}{\isasymlambda}{\isacharunderscore}{\kern0pt}\ {\isacharunderscore}{\kern0pt}{\isachardot}{\kern0pt}\ {\isacharbrackleft}{\kern0pt}{\isacharbrackright}{\kern0pt}{\isacharparenright}{\kern0pt}{\isacharparenright}{\kern0pt}\ {\isasymemptyset}\ {\isacharparenleft}{\kern0pt}\isaconst{ouniv}\ \isabound{x}{\isacharparenright}{\kern0pt}{\isacharparenright}{\kern0pt}{\isasymrbrakk}\ {\isasymLongrightarrow}\ {\isasymnot}\ {\isacharparenleft}{\kern0pt}{\isasymforall}\isabound{{\isasymGamma}}\ \isabound{u}{\isachardot}{\kern0pt}\ \isaconst{prf{\isacharunderscore}{\kern0pt}derives{\isachardot}{\kern0pt}entails}\ {\isacharparenleft}{\kern0pt}\isaconst{sri{\isacharunderscore}{\kern0pt}host{\isachardot}{\kern0pt}sri{\isacharunderscore}{\kern0pt}derives}\ \isavar{E}\ \isavar{ar}\ \isavar{ante}\ \isavar{X}\ {\isacharparenleft}{\kern0pt}{\isasymlambda}{\isacharunderscore}{\kern0pt}\ {\isacharunderscore}{\kern0pt}{\isachardot}{\kern0pt}\ {\isacharbrackleft}{\kern0pt}{\isacharbrackright}{\kern0pt}{\isacharparenright}{\kern0pt}{\isacharparenright}{\kern0pt}\ \isabound{{\isasymGamma}}\ {\isacharparenleft}{\kern0pt}\isactrlbold A\ \isactrlbold {\isasymcdot}\ {\isacharparenleft}{\kern0pt}\isactrlbold {\isasymlambda}{\isacharparenleft}{\kern0pt}{\isacharparenleft}{\kern0pt}{\isasymupharpoonleft}\isabound{u}{\isacharparenright}{\kern0pt}\ \isactrlbold {\isasymcdot}\ \isactrlbold v\isactrlsub {\isadigit{0}}\ \isactrlbold B{\isacharparenright}{\kern0pt}{\isacharparenright}{\kern0pt}{\isacharparenright}{\kern0pt}\ {\isasymlongrightarrow}\ \isaconst{prf{\isacharunderscore}{\kern0pt}derives{\isachardot}{\kern0pt}entails}\ {\isacharparenleft}{\kern0pt}\isaconst{sri{\isacharunderscore}{\kern0pt}host{\isachardot}{\kern0pt}sri{\isacharunderscore}{\kern0pt}derives}\ \isavar{E}\ \isavar{ar}\ \isavar{ante}\ \isavar{X}\ {\isacharparenleft}{\kern0pt}{\isasymlambda}{\isacharunderscore}{\kern0pt}\ {\isacharunderscore}{\kern0pt}{\isachardot}{\kern0pt}\ {\isacharbrackleft}{\kern0pt}{\isacharbrackright}{\kern0pt}{\isacharparenright}{\kern0pt}{\isacharparenright}{\kern0pt}\ \isabound{{\isasymGamma}}\ {\isacharparenleft}{\kern0pt}\isactrlbold A\ \isactrlbold {\isasymcdot}\ \isabound{u}\ \isactrlbold B{\isacharparenright}{\kern0pt}{\isacharparenright}{\kern0pt}}%
}%
\SNIP{SIGA-Paper-Statements:thm:sgm-ouniv-sound+1-0}{%
\isakeywordONE{thm}\isamarkupfalse%
\ sgm{\isacharunderscore}{\kern0pt}ouniv{\isacharunderscore}{\kern0pt}sound%
\isanewline%
}%
\SNIP{SIGA-Paper-Statements:thm:sgm-ouniv-sound+1-1}{%
\isa{{\isasymlbrakk}\isaconst{sri{\isacharunderscore}{\kern0pt}sound}\ \isavar{slt}\ \isavar{sR}\ \isavar{E}\ \isavar{ar}\ \isavar{lv}\ \isavar{ante}\ \isavar{X}{\isacharsemicolon}{\kern0pt}\ \isaconst{prf{\isacharunderscore}{\kern0pt}derives{\isachardot}{\kern0pt}entails}\ {\isacharparenleft}{\kern0pt}\isaconst{sri{\isacharunderscore}{\kern0pt}host{\isachardot}{\kern0pt}sri{\isacharunderscore}{\kern0pt}derives}\ \isavar{E}\ \isavar{ar}\ \isavar{ante}\ \isavar{X}\ {\isacharparenleft}{\kern0pt}{\isasymlambda}{\isacharunderscore}{\kern0pt}\ {\isacharunderscore}{\kern0pt}{\isachardot}{\kern0pt}\ {\isacharbrackleft}{\kern0pt}{\isacharbrackright}{\kern0pt}{\isacharparenright}{\kern0pt}{\isacharparenright}{\kern0pt}\ {\isasymemptyset}\ {\isacharparenleft}{\kern0pt}\isaconst{ouniv}\ \isavar{x}{\isacharparenright}{\kern0pt}{\isasymrbrakk}\ {\isasymLongrightarrow}\ \isavar{x}\ {\isasymin}\ {\isacharminus}{\kern0pt}\ \isaconst{diagK}}%
}%
\SNIP{SIGA-Paper-Statements:thm:sri-no-contra+1-0}{%
\isakeywordONE{thm}\isamarkupfalse%
\ sri{\isacharunderscore}{\kern0pt}no{\isacharunderscore}{\kern0pt}contra%
\isanewline%
}%
\SNIP{SIGA-Paper-Statements:thm:sri-no-contra+1-1}{%
\isa{{\isasymlbrakk}\isaconst{sri{\isacharunderscore}{\kern0pt}sound}\ \isavar{slt}\ \isavar{sR}\ \isavar{E}\ \isavar{ar}\ \isavar{lv}\ \isavar{ante}\ \isavar{X}{\isacharsemicolon}{\kern0pt}\ \isaconst{prf{\isacharunderscore}{\kern0pt}derives{\isachardot}{\kern0pt}entails}\ {\isacharparenleft}{\kern0pt}\isaconst{sri{\isacharunderscore}{\kern0pt}host{\isachardot}{\kern0pt}sri{\isacharunderscore}{\kern0pt}derives}\ \isavar{E}\ \isavar{ar}\ \isavar{ante}\ \isavar{X}\ {\isacharparenleft}{\kern0pt}{\isasymlambda}{\isacharunderscore}{\kern0pt}\ {\isacharunderscore}{\kern0pt}{\isachardot}{\kern0pt}\ {\isacharbrackleft}{\kern0pt}{\isacharbrackright}{\kern0pt}{\isacharparenright}{\kern0pt}{\isacharparenright}{\kern0pt}\ {\isasymemptyset}\ \isavar{c}{\isacharsemicolon}{\kern0pt}\ \isaconst{prf{\isacharunderscore}{\kern0pt}derives{\isachardot}{\kern0pt}entails}\ {\isacharparenleft}{\kern0pt}\isaconst{sri{\isacharunderscore}{\kern0pt}host{\isachardot}{\kern0pt}sri{\isacharunderscore}{\kern0pt}derives}\ \isavar{E}\ \isavar{ar}\ \isavar{ante}\ \isavar{X}\ {\isacharparenleft}{\kern0pt}{\isasymlambda}{\isacharunderscore}{\kern0pt}\ {\isacharunderscore}{\kern0pt}{\isachardot}{\kern0pt}\ {\isacharbrackleft}{\kern0pt}{\isacharbrackright}{\kern0pt}{\isacharparenright}{\kern0pt}{\isacharparenright}{\kern0pt}\ {\isasymemptyset}\ {\isacharparenleft}{\kern0pt}\isactrlbold {\isasymnot}\isavar{c}{\isacharparenright}{\kern0pt}{\isasymrbrakk}\ {\isasymLongrightarrow}\ \isaconst{False}}%
}%
\SNIP{SIGA-Paper-Statements:thm:sri-base-omega-true+1-0}{%
\isakeywordONE{thm}\isamarkupfalse%
\ sri{\isacharunderscore}{\kern0pt}base{\isacharunderscore}{\kern0pt}omega{\isacharunderscore}{\kern0pt}true%
\isanewline%
}%
\SNIP{SIGA-Paper-Statements:thm:sri-base-omega-true+1-1}{%
\isa{{\isasymlbrakk}\isaconst{sri{\isacharunderscore}{\kern0pt}sound}\ \isavar{slt}\ \isavar{sR}\ \isavar{E}\ \isavar{ar}\ \isavar{lv}\ \isavar{ante}\ \isavar{X}{\isacharsemicolon}{\kern0pt}\ \isaconst{prf{\isacharunderscore}{\kern0pt}derives{\isachardot}{\kern0pt}entails}\ {\isacharparenleft}{\kern0pt}\isaconst{sri{\isacharunderscore}{\kern0pt}host{\isachardot}{\kern0pt}sri{\isacharunderscore}{\kern0pt}derives}\ \isavar{E}\ \isavar{ar}\ \isavar{ante}\ \isavar{X}\ {\isacharparenleft}{\kern0pt}{\isasymlambda}{\isacharunderscore}{\kern0pt}\ {\isacharunderscore}{\kern0pt}{\isachardot}{\kern0pt}\ {\isacharbrackleft}{\kern0pt}{\isacharbrackright}{\kern0pt}{\isacharparenright}{\kern0pt}{\isacharparenright}{\kern0pt}\ {\isasymemptyset}\ \isavar{c}{\isacharsemicolon}{\kern0pt}\ \isaconst{wft}\ \isavar{c}{\isasymrbrakk}\ {\isasymLongrightarrow}\ \isaconst{omv}\ \isavar{c}\ {\isasymlbrace}\isaconst{True}{\isasymrbrace}}%
}%
\SNIP{SIGA-Paper-Statements:context:sri-host0+6-0}{%
\isakeywordONE{context}\isamarkupfalse%
\ sri{\isacharunderscore}{\kern0pt}host{\isadigit{0}}%
}%
\SNIP{SIGA-Paper-Statements:thm:sri-ir-I+1-0}{%
\isakeywordONE{thm}\isamarkupfalse%
\ sri{\isacharunderscore}{\kern0pt}ir{\isacharunderscore}{\kern0pt}I%
\isanewline%
}%
\SNIP{SIGA-Paper-Statements:thm:sri-ir-I+1-1}{%
\isa{{\isasymlbrakk}\isaconst{sri{\isacharunderscore}{\kern0pt}host{\isadigit{0}}}\ \isavar{slt}\ \isavar{sR}\ \isavar{E}\ \isavar{ar}\ \isavar{lv}\ \isavar{ante}\ \isavar{X}{\isacharsemicolon}{\kern0pt}\ \isavar{k}\ {\isasymin}\ \isavar{E}{\isacharsemicolon}{\kern0pt}\ \isaconst{length}\ \isavar{ts}\ {\isacharequal}{\kern0pt}\ \isavar{ar}\ \isavar{k}{\isacharsemicolon}{\kern0pt}\ {\isasymforall}\isabound{t}{\isasymin}\isaconst{set}\ \isavar{ts}{\isachardot}{\kern0pt}\ \isaconst{prf{\isacharunderscore}{\kern0pt}derives{\isachardot}{\kern0pt}entails}\ {\isacharparenleft}{\kern0pt}\isaconst{sri{\isacharunderscore}{\kern0pt}host{\isachardot}{\kern0pt}sri{\isacharunderscore}{\kern0pt}derives}\ \isavar{E}\ \isavar{ar}\ \isavar{ante}\ \isavar{X}\ {\isacharparenleft}{\kern0pt}{\isasymlambda}{\isacharunderscore}{\kern0pt}\ {\isacharunderscore}{\kern0pt}{\isachardot}{\kern0pt}\ {\isacharbrackleft}{\kern0pt}{\isacharbrackright}{\kern0pt}{\isacharparenright}{\kern0pt}{\isacharparenright}{\kern0pt}\ \isavar{{\isasymGamma}}\ {\isacharparenleft}{\kern0pt}\isabound{t}\ \isactrlbold N{\isacharparenright}{\kern0pt}{\isacharsemicolon}{\kern0pt}\ \isaconst{prf{\isacharunderscore}{\kern0pt}derives{\isachardot}{\kern0pt}entails}\ {\isacharparenleft}{\kern0pt}\isaconst{sri{\isacharunderscore}{\kern0pt}host{\isachardot}{\kern0pt}sri{\isacharunderscore}{\kern0pt}derives}\ \isavar{E}\ \isavar{ar}\ \isavar{ante}\ \isavar{X}\ {\isacharparenleft}{\kern0pt}{\isasymlambda}{\isacharunderscore}{\kern0pt}\ {\isacharunderscore}{\kern0pt}{\isachardot}{\kern0pt}\ {\isacharbrackleft}{\kern0pt}{\isacharbrackright}{\kern0pt}{\isacharparenright}{\kern0pt}{\isacharparenright}{\kern0pt}\ {\isacharparenleft}{\kern0pt}\isavar{ante}\ \isavar{k}\ \isavar{ts}\ {\isasymtriangleright}\ \isavar{{\isasymGamma}}{\isacharparenright}{\kern0pt}\ \isavar{b}{\isasymrbrakk}\ {\isasymLongrightarrow}\ \isaconst{prf{\isacharunderscore}{\kern0pt}derives{\isachardot}{\kern0pt}entails}\ {\isacharparenleft}{\kern0pt}\isaconst{sri{\isacharunderscore}{\kern0pt}host{\isachardot}{\kern0pt}sri{\isacharunderscore}{\kern0pt}derives}\ \isavar{E}\ \isavar{ar}\ \isavar{ante}\ \isavar{X}\ {\isacharparenleft}{\kern0pt}{\isasymlambda}{\isacharunderscore}{\kern0pt}\ {\isacharunderscore}{\kern0pt}{\isachardot}{\kern0pt}\ {\isacharbrackleft}{\kern0pt}{\isacharbrackright}{\kern0pt}{\isacharparenright}{\kern0pt}{\isacharparenright}{\kern0pt}\ \isavar{{\isasymGamma}}\ {\isacharparenleft}{\kern0pt}\isaconst{sri{\isacharunderscore}{\kern0pt}F}\ \isavar{k}\ \isavar{ts}\ \isavar{b}{\isacharparenright}{\kern0pt}}%
}%
\SNIP{SIGA-Paper-Statements:thm:sca-Ypos+1-0}{%
\isakeywordONE{thm}\isamarkupfalse%
\ sca{\isacharunderscore}{\kern0pt}Ypos%
\isanewline%
}%
\SNIP{SIGA-Paper-Statements:thm:sca-Ypos+1-1}{%
\isa{{\isasymlbrakk}\isaconst{sri{\isacharunderscore}{\kern0pt}host{\isadigit{0}}}\ \isavar{slt}\ \isavar{sR}\ \isavar{E}\ \isavar{ar}\ \isavar{lv}\ \isavar{ante}\ \isavar{X}{\isacharsemicolon}{\kern0pt}\ {\isadigit{1}}{\isadigit{0}}\ {\isasymin}\ \isavar{E}{\isacharsemicolon}{\kern0pt}\ \isavar{ar}\ {\isadigit{1}}{\isadigit{0}}\ {\isacharequal}{\kern0pt}\ {\isadigit{1}}{\isacharsemicolon}{\kern0pt}\ {\isasymAnd}\isabound{u}{\isachardot}{\kern0pt}\ \isavar{ante}\ {\isadigit{1}}{\isadigit{0}}\ {\isacharbrackleft}{\kern0pt}\isabound{u}{\isacharbrackright}{\kern0pt}\ {\isacharequal}{\kern0pt}\ \isaconst{sca{\isacharunderscore}{\kern0pt}ante}\ {\isadigit{1}}{\isadigit{0}}\ {\isacharbrackleft}{\kern0pt}\isabound{u}{\isacharbrackright}{\kern0pt}{\isacharsemicolon}{\kern0pt}\ \isaconst{wfcW}\ {\isacharparenleft}{\kern0pt}\isaconst{wftx}\ \isavar{E}{\isacharparenright}{\kern0pt}\ \isavar{{\isasymDelta}}{\isacharsemicolon}{\kern0pt}\ \isaconst{prf{\isacharunderscore}{\kern0pt}derives{\isachardot}{\kern0pt}entails}\ {\isacharparenleft}{\kern0pt}\isaconst{sri{\isacharunderscore}{\kern0pt}host{\isachardot}{\kern0pt}sri{\isacharunderscore}{\kern0pt}derives}\ \isavar{E}\ \isavar{ar}\ \isavar{ante}\ \isavar{X}\ {\isacharparenleft}{\kern0pt}{\isasymlambda}{\isacharunderscore}{\kern0pt}\ {\isacharunderscore}{\kern0pt}{\isachardot}{\kern0pt}\ {\isacharbrackleft}{\kern0pt}{\isacharbrackright}{\kern0pt}{\isacharparenright}{\kern0pt}{\isacharparenright}{\kern0pt}\ \isavar{{\isasymDelta}}\ {\isacharparenleft}{\kern0pt}\isavar{t}\ \isactrlbold N{\isacharparenright}{\kern0pt}{\isacharsemicolon}{\kern0pt}\ \isaconst{prf{\isacharunderscore}{\kern0pt}derives{\isachardot}{\kern0pt}entails}\ {\isacharparenleft}{\kern0pt}\isaconst{sri{\isacharunderscore}{\kern0pt}host{\isachardot}{\kern0pt}sri{\isacharunderscore}{\kern0pt}derives}\ \isavar{E}\ \isavar{ar}\ \isavar{ante}\ \isavar{X}\ {\isacharparenleft}{\kern0pt}{\isasymlambda}{\isacharunderscore}{\kern0pt}\ {\isacharunderscore}{\kern0pt}{\isachardot}{\kern0pt}\ {\isacharbrackleft}{\kern0pt}{\isacharbrackright}{\kern0pt}{\isacharparenright}{\kern0pt}{\isacharparenright}{\kern0pt}\ \isavar{{\isasymDelta}}\ {\isacharparenleft}{\kern0pt}\isactrlbold {\isasymnot}\isavar{t}\ \isactrlbold {\isacharequal}{\kern0pt}\ \isactrlbold {\isadigit{0}}{\isacharparenright}{\kern0pt}{\isasymrbrakk}\ {\isasymLongrightarrow}\ \isaconst{prf{\isacharunderscore}{\kern0pt}derives{\isachardot}{\kern0pt}entails}\ {\isacharparenleft}{\kern0pt}\isaconst{sri{\isacharunderscore}{\kern0pt}host{\isachardot}{\kern0pt}sri{\isacharunderscore}{\kern0pt}derives}\ \isavar{E}\ \isavar{ar}\ \isavar{ante}\ \isavar{X}\ {\isacharparenleft}{\kern0pt}{\isasymlambda}{\isacharunderscore}{\kern0pt}\ {\isacharunderscore}{\kern0pt}{\isachardot}{\kern0pt}\ {\isacharbrackleft}{\kern0pt}{\isacharbrackright}{\kern0pt}{\isacharparenright}{\kern0pt}{\isacharparenright}{\kern0pt}\ \isavar{{\isasymDelta}}\ {\isacharparenleft}{\kern0pt}\isaconst{sri{\isacharunderscore}{\kern0pt}F}\ {\isadigit{1}}{\isadigit{0}}\ {\isacharbrackleft}{\kern0pt}\isavar{t}{\isacharbrackright}{\kern0pt}\ {\isacharparenleft}{\kern0pt}\isactrlbold {\isadigit{0}}\ \isactrlbold {\isacharequal}{\kern0pt}\ \isactrlbold n{\isadigit{1}}{\isacharparenright}{\kern0pt}{\isacharparenright}{\kern0pt}}%
}%
\SNIP{SIGA-Paper-Statements:thm:sca-host-bot+1-0}{%
\isakeywordONE{thm}\isamarkupfalse%
\ sca{\isacharunderscore}{\kern0pt}host{\isacharunderscore}{\kern0pt}bot%
\isanewline%
}%
\SNIP{SIGA-Paper-Statements:thm:sca-host-bot+1-1}{%
\isa{{\isasymlbrakk}\isaconst{sri{\isacharunderscore}{\kern0pt}host{\isadigit{0}}}\ \isavar{slt}\ \isavar{sR}\ \isavar{E}\ \isavar{ar}\ \isavar{lv}\ \isavar{ante}\ \isavar{X}{\isacharsemicolon}{\kern0pt}\ {\isadigit{1}}{\isadigit{0}}\ {\isasymin}\ \isavar{E}{\isacharsemicolon}{\kern0pt}\ \isavar{ar}\ {\isadigit{1}}{\isadigit{0}}\ {\isacharequal}{\kern0pt}\ {\isadigit{1}}{\isacharsemicolon}{\kern0pt}\ {\isasymAnd}\isabound{u}{\isachardot}{\kern0pt}\ \isavar{ante}\ {\isadigit{1}}{\isadigit{0}}\ {\isacharbrackleft}{\kern0pt}\isabound{u}{\isacharbrackright}{\kern0pt}\ {\isacharequal}{\kern0pt}\ \isaconst{sca{\isacharunderscore}{\kern0pt}ante}\ {\isadigit{1}}{\isadigit{0}}\ {\isacharbrackleft}{\kern0pt}\isabound{u}{\isacharbrackright}{\kern0pt}{\isasymrbrakk}\ {\isasymLongrightarrow}\ \isaconst{prf{\isacharunderscore}{\kern0pt}derives{\isachardot}{\kern0pt}entails}\ {\isacharparenleft}{\kern0pt}\isaconst{sri{\isacharunderscore}{\kern0pt}host{\isachardot}{\kern0pt}sri{\isacharunderscore}{\kern0pt}derives}\ \isavar{E}\ \isavar{ar}\ \isavar{ante}\ \isavar{X}\ {\isacharparenleft}{\kern0pt}{\isasymlambda}{\isacharunderscore}{\kern0pt}\ {\isacharunderscore}{\kern0pt}{\isachardot}{\kern0pt}\ {\isacharbrackleft}{\kern0pt}{\isacharbrackright}{\kern0pt}{\isacharparenright}{\kern0pt}{\isacharparenright}{\kern0pt}\ {\isasymemptyset}\ {\isacharparenleft}{\kern0pt}\isactrlbold {\isadigit{0}}\ \isactrlbold {\isacharequal}{\kern0pt}\ \isactrlbold n{\isadigit{1}}{\isacharparenright}{\kern0pt}}%
}%
\SNIP{SIGA-Paper-Statements:thm:sgst-A0+1-0}{%
\isakeywordONE{thm}\isamarkupfalse%
\ sgst{\isacharunderscore}{\kern0pt}A{\isadigit{0}}%
\isanewline%
}%
\SNIP{SIGA-Paper-Statements:thm:sgst-A0+1-1}{%
\isa{{\isasymlbrakk}\isaconst{sri{\isacharunderscore}{\kern0pt}host{\isadigit{0}}}\ \isavar{slt}\ \isavar{sR}\ \isavar{E}\ \isavar{ar}\ \isavar{lv}\ \isavar{ante}\ \isavar{X}{\isacharsemicolon}{\kern0pt}\ {\isadigit{1}}{\isadigit{0}}\ {\isasymin}\ \isavar{E}{\isacharsemicolon}{\kern0pt}\ \isaconst{wfcW}\ {\isacharparenleft}{\kern0pt}\isaconst{wftx}\ \isavar{E}{\isacharparenright}{\kern0pt}\ \isavar{{\isasymDelta}}{\isasymrbrakk}\ {\isasymLongrightarrow}\ \isaconst{prf{\isacharunderscore}{\kern0pt}derives{\isachardot}{\kern0pt}entails}\ {\isacharparenleft}{\kern0pt}\isaconst{sri{\isacharunderscore}{\kern0pt}host{\isachardot}{\kern0pt}sri{\isacharunderscore}{\kern0pt}derives}\ \isavar{E}\ \isavar{ar}\ \isavar{ante}\ \isavar{X}\ {\isacharparenleft}{\kern0pt}{\isasymlambda}{\isacharunderscore}{\kern0pt}\ {\isacharunderscore}{\kern0pt}{\isachardot}{\kern0pt}\ {\isacharbrackleft}{\kern0pt}{\isacharbrackright}{\kern0pt}{\isacharparenright}{\kern0pt}{\isacharparenright}{\kern0pt}\ \isavar{{\isasymDelta}}\ {\isacharparenleft}{\kern0pt}\isaconst{sgst{\isacharunderscore}{\kern0pt}ante}\ {\isadigit{1}}{\isadigit{0}}\ {\isacharbrackleft}{\kern0pt}\isactrlbold {\isadigit{0}}{\isacharbrackright}{\kern0pt}{\isacharparenright}{\kern0pt}}%
}%
\SNIP{SIGA-Paper-Statements:thm:sgst-E0+1-0}{%
\isakeywordONE{thm}\isamarkupfalse%
\ sgst{\isacharunderscore}{\kern0pt}E{\isadigit{0}}%
\isanewline%
}%
\SNIP{SIGA-Paper-Statements:thm:sgst-E0+1-1}{%
\isa{{\isasymlbrakk}\isaconst{sri{\isacharunderscore}{\kern0pt}host{\isadigit{0}}}\ \isavar{slt}\ \isavar{sR}\ \isavar{E}\ \isavar{ar}\ \isavar{lv}\ \isavar{ante}\ \isavar{X}{\isacharsemicolon}{\kern0pt}\ {\isadigit{1}}{\isadigit{0}}\ {\isasymin}\ \isavar{E}{\isacharsemicolon}{\kern0pt}\ \isavar{ar}\ {\isadigit{1}}{\isadigit{0}}\ {\isacharequal}{\kern0pt}\ {\isadigit{1}}{\isacharsemicolon}{\kern0pt}\ {\isasymAnd}\isabound{u}{\isachardot}{\kern0pt}\ \isavar{ante}\ {\isadigit{1}}{\isadigit{0}}\ {\isacharbrackleft}{\kern0pt}\isabound{u}{\isacharbrackright}{\kern0pt}\ {\isacharequal}{\kern0pt}\ \isaconst{sgst{\isacharunderscore}{\kern0pt}ante}\ {\isadigit{1}}{\isadigit{0}}\ {\isacharbrackleft}{\kern0pt}\isabound{u}{\isacharbrackright}{\kern0pt}{\isacharsemicolon}{\kern0pt}\ \isaconst{wfcW}\ {\isacharparenleft}{\kern0pt}\isaconst{wftx}\ \isavar{E}{\isacharparenright}{\kern0pt}\ \isavar{{\isasymDelta}}{\isacharsemicolon}{\kern0pt}\ \isaconst{prf{\isacharunderscore}{\kern0pt}derives{\isachardot}{\kern0pt}entails}\ {\isacharparenleft}{\kern0pt}\isaconst{sri{\isacharunderscore}{\kern0pt}host{\isachardot}{\kern0pt}sri{\isacharunderscore}{\kern0pt}derives}\ \isavar{E}\ \isavar{ar}\ \isavar{ante}\ \isavar{X}\ {\isacharparenleft}{\kern0pt}{\isasymlambda}{\isacharunderscore}{\kern0pt}\ {\isacharunderscore}{\kern0pt}{\isachardot}{\kern0pt}\ {\isacharbrackleft}{\kern0pt}{\isacharbrackright}{\kern0pt}{\isacharparenright}{\kern0pt}{\isacharparenright}{\kern0pt}\ \isavar{{\isasymDelta}}\ {\isacharparenleft}{\kern0pt}\isaconst{sri{\isacharunderscore}{\kern0pt}F}\ {\isadigit{1}}{\isadigit{0}}\ {\isacharbrackleft}{\kern0pt}\isactrlbold {\isadigit{0}}{\isacharbrackright}{\kern0pt}\ {\isacharparenleft}{\kern0pt}\isactrlbold {\isadigit{0}}\ \isactrlbold {\isacharequal}{\kern0pt}\ \isactrlbold n{\isadigit{1}}{\isacharparenright}{\kern0pt}{\isacharparenright}{\kern0pt}{\isasymrbrakk}\ {\isasymLongrightarrow}\ \isaconst{prf{\isacharunderscore}{\kern0pt}derives{\isachardot}{\kern0pt}entails}\ {\isacharparenleft}{\kern0pt}\isaconst{sri{\isacharunderscore}{\kern0pt}host{\isachardot}{\kern0pt}sri{\isacharunderscore}{\kern0pt}derives}\ \isavar{E}\ \isavar{ar}\ \isavar{ante}\ \isavar{X}\ {\isacharparenleft}{\kern0pt}{\isasymlambda}{\isacharunderscore}{\kern0pt}\ {\isacharunderscore}{\kern0pt}{\isachardot}{\kern0pt}\ {\isacharbrackleft}{\kern0pt}{\isacharbrackright}{\kern0pt}{\isacharparenright}{\kern0pt}{\isacharparenright}{\kern0pt}\ \isavar{{\isasymDelta}}\ {\isacharparenleft}{\kern0pt}\isactrlbold {\isadigit{0}}\ \isactrlbold {\isacharequal}{\kern0pt}\ \isactrlbold n{\isadigit{1}}{\isacharparenright}{\kern0pt}}%
}%
\SNIP{SIGA-Paper-Statements:thm:sgst-I1+1-0}{%
\isakeywordONE{thm}\isamarkupfalse%
\ sgst{\isacharunderscore}{\kern0pt}I{\isadigit{1}}%
\isanewline%
}%
\SNIP{SIGA-Paper-Statements:thm:sgst-I1+1-1}{%
\isa{{\isasymlbrakk}\isaconst{sri{\isacharunderscore}{\kern0pt}host{\isadigit{0}}}\ \isavar{slt}\ \isavar{sR}\ \isavar{E}\ \isavar{ar}\ \isavar{lv}\ \isavar{ante}\ \isavar{X}{\isacharsemicolon}{\kern0pt}\ {\isadigit{1}}{\isadigit{0}}\ {\isasymin}\ \isavar{E}{\isacharsemicolon}{\kern0pt}\ \isavar{ar}\ {\isadigit{1}}{\isadigit{0}}\ {\isacharequal}{\kern0pt}\ {\isadigit{1}}{\isacharsemicolon}{\kern0pt}\ {\isasymAnd}\isabound{u}{\isachardot}{\kern0pt}\ \isavar{ante}\ {\isadigit{1}}{\isadigit{0}}\ {\isacharbrackleft}{\kern0pt}\isabound{u}{\isacharbrackright}{\kern0pt}\ {\isacharequal}{\kern0pt}\ \isaconst{sgst{\isacharunderscore}{\kern0pt}ante}\ {\isadigit{1}}{\isadigit{0}}\ {\isacharbrackleft}{\kern0pt}\isabound{u}{\isacharbrackright}{\kern0pt}{\isacharsemicolon}{\kern0pt}\ \isaconst{wfcW}\ {\isacharparenleft}{\kern0pt}\isaconst{wftx}\ \isavar{E}{\isacharparenright}{\kern0pt}\ \isavar{{\isasymDelta}}{\isasymrbrakk}\ {\isasymLongrightarrow}\ \isaconst{prf{\isacharunderscore}{\kern0pt}derives{\isachardot}{\kern0pt}entails}\ {\isacharparenleft}{\kern0pt}\isaconst{sri{\isacharunderscore}{\kern0pt}host{\isachardot}{\kern0pt}sri{\isacharunderscore}{\kern0pt}derives}\ \isavar{E}\ \isavar{ar}\ \isavar{ante}\ \isavar{X}\ {\isacharparenleft}{\kern0pt}{\isasymlambda}{\isacharunderscore}{\kern0pt}\ {\isacharunderscore}{\kern0pt}{\isachardot}{\kern0pt}\ {\isacharbrackleft}{\kern0pt}{\isacharbrackright}{\kern0pt}{\isacharparenright}{\kern0pt}{\isacharparenright}{\kern0pt}\ \isavar{{\isasymDelta}}\ {\isacharparenleft}{\kern0pt}\isaconst{sri{\isacharunderscore}{\kern0pt}F}\ {\isadigit{1}}{\isadigit{0}}\ {\isacharbrackleft}{\kern0pt}\isactrlbold n{\isadigit{1}}{\isacharbrackright}{\kern0pt}\ {\isacharparenleft}{\kern0pt}\isactrlbold {\isadigit{0}}\ \isactrlbold {\isacharequal}{\kern0pt}\ \isactrlbold n{\isadigit{1}}{\isacharparenright}{\kern0pt}{\isacharparenright}{\kern0pt}}%
}%
\SNIP{SIGA-Paper-Statements:thm:sgsi-I-suc+1-0}{%
\isakeywordONE{thm}\isamarkupfalse%
\ sgsi{\isacharunderscore}{\kern0pt}I{\isacharunderscore}{\kern0pt}suc%
\isanewline%
}%
\SNIP{SIGA-Paper-Statements:thm:sgsi-I-suc+1-1}{%
\isa{{\isasymlbrakk}\isaconst{sri{\isacharunderscore}{\kern0pt}host{\isadigit{0}}}\ \isavar{slt}\ \isavar{sR}\ \isavar{E}\ \isavar{ar}\ \isavar{lv}\ \isavar{ante}\ \isavar{X}{\isacharsemicolon}{\kern0pt}\ {\isadigit{1}}{\isadigit{0}}\ {\isasymin}\ \isavar{E}{\isacharsemicolon}{\kern0pt}\ \isavar{ar}\ {\isadigit{1}}{\isadigit{0}}\ {\isacharequal}{\kern0pt}\ {\isadigit{1}}{\isacharsemicolon}{\kern0pt}\ {\isasymAnd}\isabound{u}{\isachardot}{\kern0pt}\ \isavar{ante}\ {\isadigit{1}}{\isadigit{0}}\ {\isacharbrackleft}{\kern0pt}\isabound{u}{\isacharbrackright}{\kern0pt}\ {\isacharequal}{\kern0pt}\ \isaconst{sgst{\isacharunderscore}{\kern0pt}ante}\ {\isadigit{1}}{\isadigit{0}}\ {\isacharbrackleft}{\kern0pt}\isabound{u}{\isacharbrackright}{\kern0pt}{\isacharsemicolon}{\kern0pt}\ \isaconst{wfcW}\ {\isacharparenleft}{\kern0pt}\isaconst{wftx}\ \isavar{E}{\isacharparenright}{\kern0pt}\ \isavar{{\isasymDelta}}{\isacharsemicolon}{\kern0pt}\ {\isasymAnd}\isabound{{\isasymDelta}{\isacharprime}{\kern0pt}}{\isachardot}{\kern0pt}\ \isaconst{wfcW}\ {\isacharparenleft}{\kern0pt}\isaconst{wftx}\ \isavar{E}{\isacharparenright}{\kern0pt}\ \isabound{{\isasymDelta}{\isacharprime}{\kern0pt}}\ {\isasymLongrightarrow}\ \isaconst{prf{\isacharunderscore}{\kern0pt}derives{\isachardot}{\kern0pt}entails}\ {\isacharparenleft}{\kern0pt}\isaconst{sri{\isacharunderscore}{\kern0pt}host{\isachardot}{\kern0pt}sri{\isacharunderscore}{\kern0pt}derives}\ \isavar{E}\ \isavar{ar}\ \isavar{ante}\ \isavar{X}\ {\isacharparenleft}{\kern0pt}{\isasymlambda}{\isacharunderscore}{\kern0pt}\ {\isacharunderscore}{\kern0pt}{\isachardot}{\kern0pt}\ {\isacharbrackleft}{\kern0pt}{\isacharbrackright}{\kern0pt}{\isacharparenright}{\kern0pt}{\isacharparenright}{\kern0pt}\ \isabound{{\isasymDelta}{\isacharprime}{\kern0pt}}\ {\isacharparenleft}{\kern0pt}\isaconst{sgst{\isacharunderscore}{\kern0pt}ante}\ {\isadigit{1}}{\isadigit{0}}\ {\isacharbrackleft}{\kern0pt}\isactrlbold n\isavar{n}{\isacharbrackright}{\kern0pt}{\isacharparenright}{\kern0pt}{\isasymrbrakk}\ {\isasymLongrightarrow}\ \isaconst{prf{\isacharunderscore}{\kern0pt}derives{\isachardot}{\kern0pt}entails}\ {\isacharparenleft}{\kern0pt}\isaconst{sri{\isacharunderscore}{\kern0pt}host{\isachardot}{\kern0pt}sri{\isacharunderscore}{\kern0pt}derives}\ \isavar{E}\ \isavar{ar}\ \isavar{ante}\ \isavar{X}\ {\isacharparenleft}{\kern0pt}{\isasymlambda}{\isacharunderscore}{\kern0pt}\ {\isacharunderscore}{\kern0pt}{\isachardot}{\kern0pt}\ {\isacharbrackleft}{\kern0pt}{\isacharbrackright}{\kern0pt}{\isacharparenright}{\kern0pt}{\isacharparenright}{\kern0pt}\ \isavar{{\isasymDelta}}\ {\isacharparenleft}{\kern0pt}\isaconst{sri{\isacharunderscore}{\kern0pt}F}\ {\isadigit{1}}{\isadigit{0}}\ {\isacharbrackleft}{\kern0pt}\isactrlbold n\isaconst{Suc}\ \isavar{n}{\isacharbrackright}{\kern0pt}\ {\isacharparenleft}{\kern0pt}\isactrlbold {\isadigit{0}}\ \isactrlbold {\isacharequal}{\kern0pt}\ \isactrlbold n{\isadigit{1}}{\isacharparenright}{\kern0pt}{\isacharparenright}{\kern0pt}}%
}%
\SNIP{SIGA-Paper-Statements:thm:sgsi-A-suc+1-0}{%
\isakeywordONE{thm}\isamarkupfalse%
\ sgsi{\isacharunderscore}{\kern0pt}A{\isacharunderscore}{\kern0pt}suc%
\isanewline%
}%
\SNIP{SIGA-Paper-Statements:thm:sgsi-A-suc+1-1}{%
\isa{{\isasymlbrakk}\isaconst{sri{\isacharunderscore}{\kern0pt}host{\isadigit{0}}}\ \isavar{slt}\ \isavar{sR}\ \isavar{E}\ \isavar{ar}\ \isavar{lv}\ \isavar{ante}\ \isavar{X}{\isacharsemicolon}{\kern0pt}\ {\isadigit{1}}{\isadigit{0}}\ {\isasymin}\ \isavar{E}{\isacharsemicolon}{\kern0pt}\ \isaconst{wfcW}\ {\isacharparenleft}{\kern0pt}\isaconst{wftx}\ \isavar{E}{\isacharparenright}{\kern0pt}\ \isavar{{\isasymDelta}}{\isacharsemicolon}{\kern0pt}\ {\isasymAnd}\isabound{{\isasymDelta}{\isacharprime}{\kern0pt}}{\isachardot}{\kern0pt}\ \isaconst{wfcW}\ {\isacharparenleft}{\kern0pt}\isaconst{wftx}\ \isavar{E}{\isacharparenright}{\kern0pt}\ \isabound{{\isasymDelta}{\isacharprime}{\kern0pt}}\ {\isasymLongrightarrow}\ \isaconst{prf{\isacharunderscore}{\kern0pt}derives{\isachardot}{\kern0pt}entails}\ {\isacharparenleft}{\kern0pt}\isaconst{sri{\isacharunderscore}{\kern0pt}host{\isachardot}{\kern0pt}sri{\isacharunderscore}{\kern0pt}derives}\ \isavar{E}\ \isavar{ar}\ \isavar{ante}\ \isavar{X}\ {\isacharparenleft}{\kern0pt}{\isasymlambda}{\isacharunderscore}{\kern0pt}\ {\isacharunderscore}{\kern0pt}{\isachardot}{\kern0pt}\ {\isacharbrackleft}{\kern0pt}{\isacharbrackright}{\kern0pt}{\isacharparenright}{\kern0pt}{\isacharparenright}{\kern0pt}\ \isabound{{\isasymDelta}{\isacharprime}{\kern0pt}}\ {\isacharparenleft}{\kern0pt}\isaconst{sri{\isacharunderscore}{\kern0pt}F}\ {\isadigit{1}}{\isadigit{0}}\ {\isacharbrackleft}{\kern0pt}\isactrlbold n\isavar{n}{\isacharbrackright}{\kern0pt}\ {\isacharparenleft}{\kern0pt}\isactrlbold {\isadigit{0}}\ \isactrlbold {\isacharequal}{\kern0pt}\ \isactrlbold n{\isadigit{1}}{\isacharparenright}{\kern0pt}{\isacharparenright}{\kern0pt}{\isasymrbrakk}\ {\isasymLongrightarrow}\ \isaconst{prf{\isacharunderscore}{\kern0pt}derives{\isachardot}{\kern0pt}entails}\ {\isacharparenleft}{\kern0pt}\isaconst{sri{\isacharunderscore}{\kern0pt}host{\isachardot}{\kern0pt}sri{\isacharunderscore}{\kern0pt}derives}\ \isavar{E}\ \isavar{ar}\ \isavar{ante}\ \isavar{X}\ {\isacharparenleft}{\kern0pt}{\isasymlambda}{\isacharunderscore}{\kern0pt}\ {\isacharunderscore}{\kern0pt}{\isachardot}{\kern0pt}\ {\isacharbrackleft}{\kern0pt}{\isacharbrackright}{\kern0pt}{\isacharparenright}{\kern0pt}{\isacharparenright}{\kern0pt}\ \isavar{{\isasymDelta}}\ {\isacharparenleft}{\kern0pt}\isaconst{sgst{\isacharunderscore}{\kern0pt}ante}\ {\isadigit{1}}{\isadigit{0}}\ {\isacharbrackleft}{\kern0pt}\isactrlbold n\isaconst{Suc}\ \isavar{n}{\isacharbrackright}{\kern0pt}{\isacharparenright}{\kern0pt}}%
}%
\SNIP{SIGA-Paper-Statements:thm:sgsi-excl+1-0}{%
\isakeywordONE{thm}\isamarkupfalse%
\ sgsi{\isacharunderscore}{\kern0pt}excl%
\isanewline%
}%
\SNIP{SIGA-Paper-Statements:thm:sgsi-excl+1-1}{%
\isa{{\isasymlbrakk}\isaconst{sri{\isacharunderscore}{\kern0pt}host{\isadigit{0}}}\ \isavar{slt}\ \isavar{sR}\ \isavar{E}\ \isavar{ar}\ \isavar{lv}\ \isavar{ante}\ \isavar{X}{\isacharsemicolon}{\kern0pt}\ {\isadigit{1}}{\isadigit{0}}\ {\isasymin}\ \isavar{E}{\isacharsemicolon}{\kern0pt}\ \isavar{ar}\ {\isadigit{1}}{\isadigit{0}}\ {\isacharequal}{\kern0pt}\ {\isadigit{1}}{\isacharsemicolon}{\kern0pt}\ {\isasymAnd}\isabound{u}{\isachardot}{\kern0pt}\ \isavar{ante}\ {\isadigit{1}}{\isadigit{0}}\ {\isacharbrackleft}{\kern0pt}\isabound{u}{\isacharbrackright}{\kern0pt}\ {\isacharequal}{\kern0pt}\ \isaconst{sgst{\isacharunderscore}{\kern0pt}ante}\ {\isadigit{1}}{\isadigit{0}}\ {\isacharbrackleft}{\kern0pt}\isabound{u}{\isacharbrackright}{\kern0pt}{\isacharsemicolon}{\kern0pt}\ \isaconst{prf{\isacharunderscore}{\kern0pt}derives{\isachardot}{\kern0pt}entails}\ {\isacharparenleft}{\kern0pt}\isaconst{sri{\isacharunderscore}{\kern0pt}host{\isachardot}{\kern0pt}sri{\isacharunderscore}{\kern0pt}derives}\ \isavar{E}\ \isavar{ar}\ \isavar{ante}\ \isavar{X}\ {\isacharparenleft}{\kern0pt}{\isasymlambda}{\isacharunderscore}{\kern0pt}\ {\isacharunderscore}{\kern0pt}{\isachardot}{\kern0pt}\ {\isacharbrackleft}{\kern0pt}{\isacharbrackright}{\kern0pt}{\isacharparenright}{\kern0pt}{\isacharparenright}{\kern0pt}\ \isavar{{\isasymDelta}}\ {\isacharparenleft}{\kern0pt}\isaconst{sgst{\isacharunderscore}{\kern0pt}ante}\ {\isadigit{1}}{\isadigit{0}}\ {\isacharbrackleft}{\kern0pt}\isavar{t}{\isacharbrackright}{\kern0pt}{\isacharparenright}{\kern0pt}{\isacharsemicolon}{\kern0pt}\ \isaconst{prf{\isacharunderscore}{\kern0pt}derives{\isachardot}{\kern0pt}entails}\ {\isacharparenleft}{\kern0pt}\isaconst{sri{\isacharunderscore}{\kern0pt}host{\isachardot}{\kern0pt}sri{\isacharunderscore}{\kern0pt}derives}\ \isavar{E}\ \isavar{ar}\ \isavar{ante}\ \isavar{X}\ {\isacharparenleft}{\kern0pt}{\isasymlambda}{\isacharunderscore}{\kern0pt}\ {\isacharunderscore}{\kern0pt}{\isachardot}{\kern0pt}\ {\isacharbrackleft}{\kern0pt}{\isacharbrackright}{\kern0pt}{\isacharparenright}{\kern0pt}{\isacharparenright}{\kern0pt}\ \isavar{{\isasymDelta}}\ {\isacharparenleft}{\kern0pt}\isaconst{sri{\isacharunderscore}{\kern0pt}F}\ {\isadigit{1}}{\isadigit{0}}\ {\isacharbrackleft}{\kern0pt}\isavar{t}{\isacharbrackright}{\kern0pt}\ {\isacharparenleft}{\kern0pt}\isactrlbold {\isadigit{0}}\ \isactrlbold {\isacharequal}{\kern0pt}\ \isactrlbold n{\isadigit{1}}{\isacharparenright}{\kern0pt}{\isacharparenright}{\kern0pt}{\isasymrbrakk}\ {\isasymLongrightarrow}\ \isaconst{prf{\isacharunderscore}{\kern0pt}derives{\isachardot}{\kern0pt}entails}\ {\isacharparenleft}{\kern0pt}\isaconst{sri{\isacharunderscore}{\kern0pt}host{\isachardot}{\kern0pt}sri{\isacharunderscore}{\kern0pt}derives}\ \isavar{E}\ \isavar{ar}\ \isavar{ante}\ \isavar{X}\ {\isacharparenleft}{\kern0pt}{\isasymlambda}{\isacharunderscore}{\kern0pt}\ {\isacharunderscore}{\kern0pt}{\isachardot}{\kern0pt}\ {\isacharbrackleft}{\kern0pt}{\isacharbrackright}{\kern0pt}{\isacharparenright}{\kern0pt}{\isacharparenright}{\kern0pt}\ \isavar{{\isasymDelta}}\ {\isacharparenleft}{\kern0pt}\isactrlbold {\isadigit{0}}\ \isactrlbold {\isacharequal}{\kern0pt}\ \isactrlbold n{\isadigit{1}}{\isacharparenright}{\kern0pt}}%
}%
\SNIP{SIGA-Paper-Statements:thm:sgsi-par-gen+1-0}{%
\isakeywordONE{thm}\isamarkupfalse%
\ sgsi{\isacharunderscore}{\kern0pt}par{\isacharunderscore}{\kern0pt}gen%
\isanewline%
}%
\SNIP{SIGA-Paper-Statements:thm:sgsi-par-gen+1-1}{%
\isa{{\isasymlbrakk}\isaconst{sri{\isacharunderscore}{\kern0pt}host{\isadigit{0}}}\ \isavar{slt}\ \isavar{sR}\ \isavar{E}\ \isavar{ar}\ \isavar{lv}\ \isavar{ante}\ \isavar{X}{\isacharsemicolon}{\kern0pt}\ {\isadigit{1}}{\isadigit{0}}\ {\isasymin}\ \isavar{E}{\isacharsemicolon}{\kern0pt}\ \isavar{ar}\ {\isadigit{1}}{\isadigit{0}}\ {\isacharequal}{\kern0pt}\ {\isadigit{1}}{\isacharsemicolon}{\kern0pt}\ {\isasymAnd}\isabound{u}{\isachardot}{\kern0pt}\ \isavar{ante}\ {\isadigit{1}}{\isadigit{0}}\ {\isacharbrackleft}{\kern0pt}\isabound{u}{\isacharbrackright}{\kern0pt}\ {\isacharequal}{\kern0pt}\ \isaconst{sgst{\isacharunderscore}{\kern0pt}ante}\ {\isadigit{1}}{\isadigit{0}}\ {\isacharbrackleft}{\kern0pt}\isabound{u}{\isacharbrackright}{\kern0pt}{\isacharsemicolon}{\kern0pt}\ \isaconst{wfcW}\ {\isacharparenleft}{\kern0pt}\isaconst{wftx}\ \isavar{E}{\isacharparenright}{\kern0pt}\ \isavar{{\isasymDelta}}{\isasymrbrakk}\ {\isasymLongrightarrow}\ {\isacharparenleft}{\kern0pt}\isaconst{even}\ \isavar{n}\ {\isasymlongrightarrow}\ \isaconst{prf{\isacharunderscore}{\kern0pt}derives{\isachardot}{\kern0pt}entails}\ {\isacharparenleft}{\kern0pt}\isaconst{sri{\isacharunderscore}{\kern0pt}host{\isachardot}{\kern0pt}sri{\isacharunderscore}{\kern0pt}derives}\ \isavar{E}\ \isavar{ar}\ \isavar{ante}\ \isavar{X}\ {\isacharparenleft}{\kern0pt}{\isasymlambda}{\isacharunderscore}{\kern0pt}\ {\isacharunderscore}{\kern0pt}{\isachardot}{\kern0pt}\ {\isacharbrackleft}{\kern0pt}{\isacharbrackright}{\kern0pt}{\isacharparenright}{\kern0pt}{\isacharparenright}{\kern0pt}\ \isavar{{\isasymDelta}}\ {\isacharparenleft}{\kern0pt}\isaconst{sgst{\isacharunderscore}{\kern0pt}ante}\ {\isadigit{1}}{\isadigit{0}}\ {\isacharbrackleft}{\kern0pt}\isactrlbold n\isavar{n}{\isacharbrackright}{\kern0pt}{\isacharparenright}{\kern0pt}{\isacharparenright}{\kern0pt}\ {\isasymand}\ {\isacharparenleft}{\kern0pt}\isaconst{odd}\ \isavar{n}\ {\isasymlongrightarrow}\ \isaconst{prf{\isacharunderscore}{\kern0pt}derives{\isachardot}{\kern0pt}entails}\ {\isacharparenleft}{\kern0pt}\isaconst{sri{\isacharunderscore}{\kern0pt}host{\isachardot}{\kern0pt}sri{\isacharunderscore}{\kern0pt}derives}\ \isavar{E}\ \isavar{ar}\ \isavar{ante}\ \isavar{X}\ {\isacharparenleft}{\kern0pt}{\isasymlambda}{\isacharunderscore}{\kern0pt}\ {\isacharunderscore}{\kern0pt}{\isachardot}{\kern0pt}\ {\isacharbrackleft}{\kern0pt}{\isacharbrackright}{\kern0pt}{\isacharparenright}{\kern0pt}{\isacharparenright}{\kern0pt}\ \isavar{{\isasymDelta}}\ {\isacharparenleft}{\kern0pt}\isaconst{sri{\isacharunderscore}{\kern0pt}F}\ {\isadigit{1}}{\isadigit{0}}\ {\isacharbrackleft}{\kern0pt}\isactrlbold n\isavar{n}{\isacharbrackright}{\kern0pt}\ {\isacharparenleft}{\kern0pt}\isactrlbold {\isadigit{0}}\ \isactrlbold {\isacharequal}{\kern0pt}\ \isactrlbold n{\isadigit{1}}{\isacharparenright}{\kern0pt}{\isacharparenright}{\kern0pt}{\isacharparenright}{\kern0pt}}%
}%
\SNIP{SIGA-Paper-Statements:thm:sgsi-iff-gen+1-0}{%
\isakeywordONE{thm}\isamarkupfalse%
\ sgsi{\isacharunderscore}{\kern0pt}iff{\isacharunderscore}{\kern0pt}gen%
\isanewline%
}%
\SNIP{SIGA-Paper-Statements:thm:sgsi-iff-gen+1-1}{%
\isa{{\isasymlbrakk}\isaconst{sri{\isacharunderscore}{\kern0pt}host{\isadigit{0}}}\ \isavar{slt}\ \isavar{sR}\ \isavar{E}\ \isavar{ar}\ \isavar{lv}\ \isavar{ante}\ \isavar{X}{\isacharsemicolon}{\kern0pt}\ {\isadigit{1}}{\isadigit{0}}\ {\isasymin}\ \isavar{E}{\isacharsemicolon}{\kern0pt}\ \isavar{ar}\ {\isadigit{1}}{\isadigit{0}}\ {\isacharequal}{\kern0pt}\ {\isadigit{1}}{\isacharsemicolon}{\kern0pt}\ {\isasymAnd}\isabound{u}{\isachardot}{\kern0pt}\ \isavar{ante}\ {\isadigit{1}}{\isadigit{0}}\ {\isacharbrackleft}{\kern0pt}\isabound{u}{\isacharbrackright}{\kern0pt}\ {\isacharequal}{\kern0pt}\ \isaconst{sgst{\isacharunderscore}{\kern0pt}ante}\ {\isadigit{1}}{\isadigit{0}}\ {\isacharbrackleft}{\kern0pt}\isabound{u}{\isacharbrackright}{\kern0pt}{\isacharsemicolon}{\kern0pt}\ {\isasymnot}\ \isaconst{prf{\isacharunderscore}{\kern0pt}derives{\isachardot}{\kern0pt}entails}\ {\isacharparenleft}{\kern0pt}\isaconst{sri{\isacharunderscore}{\kern0pt}host{\isachardot}{\kern0pt}sri{\isacharunderscore}{\kern0pt}derives}\ \isavar{E}\ \isavar{ar}\ \isavar{ante}\ \isavar{X}\ {\isacharparenleft}{\kern0pt}{\isasymlambda}{\isacharunderscore}{\kern0pt}\ {\isacharunderscore}{\kern0pt}{\isachardot}{\kern0pt}\ {\isacharbrackleft}{\kern0pt}{\isacharbrackright}{\kern0pt}{\isacharparenright}{\kern0pt}{\isacharparenright}{\kern0pt}\ {\isasymemptyset}\ {\isacharparenleft}{\kern0pt}\isactrlbold {\isadigit{0}}\ \isactrlbold {\isacharequal}{\kern0pt}\ \isactrlbold n{\isadigit{1}}{\isacharparenright}{\kern0pt}{\isasymrbrakk}\ {\isasymLongrightarrow}\ \isaconst{prf{\isacharunderscore}{\kern0pt}derives{\isachardot}{\kern0pt}entails}\ {\isacharparenleft}{\kern0pt}\isaconst{sri{\isacharunderscore}{\kern0pt}host{\isachardot}{\kern0pt}sri{\isacharunderscore}{\kern0pt}derives}\ \isavar{E}\ \isavar{ar}\ \isavar{ante}\ \isavar{X}\ {\isacharparenleft}{\kern0pt}{\isasymlambda}{\isacharunderscore}{\kern0pt}\ {\isacharunderscore}{\kern0pt}{\isachardot}{\kern0pt}\ {\isacharbrackleft}{\kern0pt}{\isacharbrackright}{\kern0pt}{\isacharparenright}{\kern0pt}{\isacharparenright}{\kern0pt}\ {\isasymemptyset}\ {\isacharparenleft}{\kern0pt}\isaconst{sri{\isacharunderscore}{\kern0pt}F}\ {\isadigit{1}}{\isadigit{0}}\ {\isacharbrackleft}{\kern0pt}\isactrlbold n\isavar{n}{\isacharbrackright}{\kern0pt}\ {\isacharparenleft}{\kern0pt}\isactrlbold {\isadigit{0}}\ \isactrlbold {\isacharequal}{\kern0pt}\ \isactrlbold n{\isadigit{1}}{\isacharparenright}{\kern0pt}{\isacharparenright}{\kern0pt}\ {\isacharequal}{\kern0pt}\ \isaconst{odd}\ \isavar{n}\isasep\isanewline
}%
\SNIP{SIGA-Paper-Statements:thm:sgsi-iff-gen+1-2}{%
{\isasymlbrakk}\isaconst{sri{\isacharunderscore}{\kern0pt}host{\isadigit{0}}}\ \isavar{slt}\ \isavar{sR}\ \isavar{E}\ \isavar{ar}\ \isavar{lv}\ \isavar{ante}\ \isavar{X}{\isacharsemicolon}{\kern0pt}\ {\isadigit{1}}{\isadigit{0}}\ {\isasymin}\ \isavar{E}{\isacharsemicolon}{\kern0pt}\ \isavar{ar}\ {\isadigit{1}}{\isadigit{0}}\ {\isacharequal}{\kern0pt}\ {\isadigit{1}}{\isacharsemicolon}{\kern0pt}\ {\isasymAnd}\isabound{u}{\isachardot}{\kern0pt}\ \isavar{ante}\ {\isadigit{1}}{\isadigit{0}}\ {\isacharbrackleft}{\kern0pt}\isabound{u}{\isacharbrackright}{\kern0pt}\ {\isacharequal}{\kern0pt}\ \isaconst{sgst{\isacharunderscore}{\kern0pt}ante}\ {\isadigit{1}}{\isadigit{0}}\ {\isacharbrackleft}{\kern0pt}\isabound{u}{\isacharbrackright}{\kern0pt}{\isacharsemicolon}{\kern0pt}\ {\isasymnot}\ \isaconst{prf{\isacharunderscore}{\kern0pt}derives{\isachardot}{\kern0pt}entails}\ {\isacharparenleft}{\kern0pt}\isaconst{sri{\isacharunderscore}{\kern0pt}host{\isachardot}{\kern0pt}sri{\isacharunderscore}{\kern0pt}derives}\ \isavar{E}\ \isavar{ar}\ \isavar{ante}\ \isavar{X}\ {\isacharparenleft}{\kern0pt}{\isasymlambda}{\isacharunderscore}{\kern0pt}\ {\isacharunderscore}{\kern0pt}{\isachardot}{\kern0pt}\ {\isacharbrackleft}{\kern0pt}{\isacharbrackright}{\kern0pt}{\isacharparenright}{\kern0pt}{\isacharparenright}{\kern0pt}\ {\isasymemptyset}\ {\isacharparenleft}{\kern0pt}\isactrlbold {\isadigit{0}}\ \isactrlbold {\isacharequal}{\kern0pt}\ \isactrlbold n{\isadigit{1}}{\isacharparenright}{\kern0pt}{\isasymrbrakk}\ {\isasymLongrightarrow}\ \isaconst{prf{\isacharunderscore}{\kern0pt}derives{\isachardot}{\kern0pt}entails}\ {\isacharparenleft}{\kern0pt}\isaconst{sri{\isacharunderscore}{\kern0pt}host{\isachardot}{\kern0pt}sri{\isacharunderscore}{\kern0pt}derives}\ \isavar{E}\ \isavar{ar}\ \isavar{ante}\ \isavar{X}\ {\isacharparenleft}{\kern0pt}{\isasymlambda}{\isacharunderscore}{\kern0pt}\ {\isacharunderscore}{\kern0pt}{\isachardot}{\kern0pt}\ {\isacharbrackleft}{\kern0pt}{\isacharbrackright}{\kern0pt}{\isacharparenright}{\kern0pt}{\isacharparenright}{\kern0pt}\ {\isacharbraceleft}{\kern0pt}{\isacharbar}{\kern0pt}\isaconst{sri{\isacharunderscore}{\kern0pt}F}\ {\isadigit{1}}{\isadigit{0}}\ {\isacharbrackleft}{\kern0pt}\isactrlbold n\isavar{n}{\isacharbrackright}{\kern0pt}\ {\isacharparenleft}{\kern0pt}\isactrlbold {\isadigit{0}}\ \isactrlbold {\isacharequal}{\kern0pt}\ \isactrlbold n{\isadigit{1}}{\isacharparenright}{\kern0pt}{\isacharbar}{\kern0pt}{\isacharbraceright}{\kern0pt}\ {\isacharparenleft}{\kern0pt}\isactrlbold {\isadigit{0}}\ \isactrlbold {\isacharequal}{\kern0pt}\ \isactrlbold n{\isadigit{1}}{\isacharparenright}{\kern0pt}\ {\isacharequal}{\kern0pt}\ \isaconst{even}\ \isavar{n}}%
}%
\SNIP{SIGA-Paper-Statements:thm:sgsi-from-F1-gen+1-0}{%
\isakeywordONE{thm}\isamarkupfalse%
\ sgsi{\isacharunderscore}{\kern0pt}from{\isacharunderscore}{\kern0pt}F{\isadigit{1}}{\isacharunderscore}{\kern0pt}gen%
\isanewline%
}%
\SNIP{SIGA-Paper-Statements:thm:sgsi-from-F1-gen+1-1}{%
\isa{{\isasymlbrakk}\isaconst{sri{\isacharunderscore}{\kern0pt}host{\isadigit{0}}}\ \isavar{slt}\ \isavar{sR}\ \isavar{E}\ \isavar{ar}\ \isavar{lv}\ \isavar{ante}\ \isavar{X}{\isacharsemicolon}{\kern0pt}\ {\isasymAnd}\isabound{P}\ \isabound{{\isasymGamma}}\ \isabound{c}{\isachardot}{\kern0pt}\ \isaconst{sri{\isacharunderscore}{\kern0pt}tab{\isachardot}{\kern0pt}sgsi{\isacharunderscore}{\kern0pt}ind}\ \isavar{E}\ \isabound{P}\ \isabound{{\isasymGamma}}\ \isabound{c}\ {\isasymLongrightarrow}\ \isavar{X}\ \isabound{P}\ \isabound{{\isasymGamma}}\ \isabound{c}{\isacharsemicolon}{\kern0pt}\ {\isadigit{1}}{\isadigit{0}}\ {\isasymin}\ \isavar{E}{\isasymrbrakk}\ {\isasymLongrightarrow}\ \isaconst{prf{\isacharunderscore}{\kern0pt}derives{\isachardot}{\kern0pt}entails}\ {\isacharparenleft}{\kern0pt}\isaconst{sri{\isacharunderscore}{\kern0pt}host{\isachardot}{\kern0pt}sri{\isacharunderscore}{\kern0pt}derives}\ \isavar{E}\ \isavar{ar}\ \isavar{ante}\ \isavar{X}\ {\isacharparenleft}{\kern0pt}{\isasymlambda}{\isacharunderscore}{\kern0pt}\ {\isacharunderscore}{\kern0pt}{\isachardot}{\kern0pt}\ {\isacharbrackleft}{\kern0pt}{\isacharbrackright}{\kern0pt}{\isacharparenright}{\kern0pt}{\isacharparenright}{\kern0pt}\ {\isacharbraceleft}{\kern0pt}{\isacharbar}{\kern0pt}\isaconst{sri{\isacharunderscore}{\kern0pt}F}\ {\isadigit{1}}{\isadigit{0}}\ {\isacharbrackleft}{\kern0pt}\isactrlbold n{\isadigit{1}}{\isacharbrackright}{\kern0pt}\ {\isacharparenleft}{\kern0pt}\isactrlbold {\isadigit{0}}\ \isactrlbold {\isacharequal}{\kern0pt}\ \isactrlbold n{\isadigit{1}}{\isacharparenright}{\kern0pt}{\isacharbar}{\kern0pt}{\isacharbraceright}{\kern0pt}\ {\isacharparenleft}{\kern0pt}\isactrlbold {\isadigit{0}}\ \isactrlbold {\isacharequal}{\kern0pt}\ \isactrlbold n{\isadigit{1}}{\isacharparenright}{\kern0pt}}%
}%
\SNIP{SIGA-Paper-Statements:thm:sgsi-ext-bot-gen+1-0}{%
\isakeywordONE{thm}\isamarkupfalse%
\ sgsi{\isacharunderscore}{\kern0pt}ext{\isacharunderscore}{\kern0pt}bot{\isacharunderscore}{\kern0pt}gen%
\isanewline%
}%
\SNIP{SIGA-Paper-Statements:thm:sgsi-ext-bot-gen+1-1}{%
\isa{{\isasymlbrakk}\isaconst{sri{\isacharunderscore}{\kern0pt}host{\isadigit{0}}}\ \isavar{slt}\ \isavar{sR}\ \isavar{E}\ \isavar{ar}\ \isavar{lv}\ \isavar{ante}\ \isavar{X}{\isacharsemicolon}{\kern0pt}\ {\isasymAnd}\isabound{P}\ \isabound{{\isasymGamma}}\ \isabound{c}{\isachardot}{\kern0pt}\ \isaconst{sri{\isacharunderscore}{\kern0pt}tab{\isachardot}{\kern0pt}sgsi{\isacharunderscore}{\kern0pt}ind}\ \isavar{E}\ \isabound{P}\ \isabound{{\isasymGamma}}\ \isabound{c}\ {\isasymLongrightarrow}\ \isavar{X}\ \isabound{P}\ \isabound{{\isasymGamma}}\ \isabound{c}{\isacharsemicolon}{\kern0pt}\ {\isadigit{1}}{\isadigit{0}}\ {\isasymin}\ \isavar{E}{\isacharsemicolon}{\kern0pt}\ \isavar{ar}\ {\isadigit{1}}{\isadigit{0}}\ {\isacharequal}{\kern0pt}\ {\isadigit{1}}{\isacharsemicolon}{\kern0pt}\ {\isasymAnd}\isabound{u}{\isachardot}{\kern0pt}\ \isavar{ante}\ {\isadigit{1}}{\isadigit{0}}\ {\isacharbrackleft}{\kern0pt}\isabound{u}{\isacharbrackright}{\kern0pt}\ {\isacharequal}{\kern0pt}\ \isaconst{sgst{\isacharunderscore}{\kern0pt}ante}\ {\isadigit{1}}{\isadigit{0}}\ {\isacharbrackleft}{\kern0pt}\isabound{u}{\isacharbrackright}{\kern0pt}{\isasymrbrakk}\ {\isasymLongrightarrow}\ \isaconst{prf{\isacharunderscore}{\kern0pt}derives{\isachardot}{\kern0pt}entails}\ {\isacharparenleft}{\kern0pt}\isaconst{sri{\isacharunderscore}{\kern0pt}host{\isachardot}{\kern0pt}sri{\isacharunderscore}{\kern0pt}derives}\ \isavar{E}\ \isavar{ar}\ \isavar{ante}\ \isavar{X}\ {\isacharparenleft}{\kern0pt}{\isasymlambda}{\isacharunderscore}{\kern0pt}\ {\isacharunderscore}{\kern0pt}{\isachardot}{\kern0pt}\ {\isacharbrackleft}{\kern0pt}{\isacharbrackright}{\kern0pt}{\isacharparenright}{\kern0pt}{\isacharparenright}{\kern0pt}\ {\isasymemptyset}\ {\isacharparenleft}{\kern0pt}\isactrlbold {\isadigit{0}}\ \isactrlbold {\isacharequal}{\kern0pt}\ \isactrlbold n{\isadigit{1}}{\isacharparenright}{\kern0pt}}%
}%
\SNIP{SIGA-Paper-Statements:thm:sgsi-F0-bot-row+1-0}{%
\isakeywordONE{thm}\isamarkupfalse%
\ sgsi{\isacharunderscore}{\kern0pt}F{\isadigit{0}}{\isacharunderscore}{\kern0pt}bot{\isacharunderscore}{\kern0pt}row%
\isanewline%
}%
\SNIP{SIGA-Paper-Statements:thm:sgsi-F0-bot-row+1-1}{%
\isa{{\isasymlbrakk}\isaconst{sri{\isacharunderscore}{\kern0pt}host{\isadigit{0}}}\ \isavar{slt}\ \isavar{sR}\ \isavar{E}\ \isavar{ar}\ \isavar{lv}\ \isavar{ante}\ \isavar{X}{\isacharsemicolon}{\kern0pt}\ {\isasymAnd}\isabound{P}\ \isabound{{\isasymGamma}}\ \isabound{c}{\isachardot}{\kern0pt}\ \isaconst{sri{\isacharunderscore}{\kern0pt}tab{\isachardot}{\kern0pt}sgsi{\isacharunderscore}{\kern0pt}ind}\ \isavar{E}\ \isabound{P}\ \isabound{{\isasymGamma}}\ \isabound{c}\ {\isasymLongrightarrow}\ \isavar{X}\ \isabound{P}\ \isabound{{\isasymGamma}}\ \isabound{c}{\isacharsemicolon}{\kern0pt}\ \isaconst{prf{\isacharunderscore}{\kern0pt}derives{\isachardot}{\kern0pt}entails}\ {\isacharparenleft}{\kern0pt}\isaconst{sri{\isacharunderscore}{\kern0pt}host{\isachardot}{\kern0pt}sri{\isacharunderscore}{\kern0pt}derives}\ \isavar{E}\ \isavar{ar}\ \isavar{ante}\ \isavar{X}\ {\isacharparenleft}{\kern0pt}{\isasymlambda}{\isacharunderscore}{\kern0pt}\ {\isacharunderscore}{\kern0pt}{\isachardot}{\kern0pt}\ {\isacharbrackleft}{\kern0pt}{\isacharbrackright}{\kern0pt}{\isacharparenright}{\kern0pt}{\isacharparenright}{\kern0pt}\ \isavar{{\isasymDelta}}\ {\isacharparenleft}{\kern0pt}\isaconst{sri{\isacharunderscore}{\kern0pt}F}\ {\isadigit{1}}{\isadigit{0}}\ {\isacharbrackleft}{\kern0pt}\isactrlbold {\isadigit{0}}{\isacharbrackright}{\kern0pt}\ {\isacharparenleft}{\kern0pt}\isactrlbold {\isadigit{0}}\ \isactrlbold {\isacharequal}{\kern0pt}\ \isactrlbold n{\isadigit{1}}{\isacharparenright}{\kern0pt}{\isacharparenright}{\kern0pt}{\isasymrbrakk}\ {\isasymLongrightarrow}\ \isaconst{prf{\isacharunderscore}{\kern0pt}derives{\isachardot}{\kern0pt}entails}\ {\isacharparenleft}{\kern0pt}\isaconst{sri{\isacharunderscore}{\kern0pt}host{\isachardot}{\kern0pt}sri{\isacharunderscore}{\kern0pt}derives}\ \isavar{E}\ \isavar{ar}\ \isavar{ante}\ \isavar{X}\ {\isacharparenleft}{\kern0pt}{\isasymlambda}{\isacharunderscore}{\kern0pt}\ {\isacharunderscore}{\kern0pt}{\isachardot}{\kern0pt}\ {\isacharbrackleft}{\kern0pt}{\isacharbrackright}{\kern0pt}{\isacharparenright}{\kern0pt}{\isacharparenright}{\kern0pt}\ \isavar{{\isasymDelta}}\ {\isacharparenleft}{\kern0pt}\isactrlbold {\isadigit{0}}\ \isactrlbold {\isacharequal}{\kern0pt}\ \isactrlbold n{\isadigit{1}}{\isacharparenright}{\kern0pt}}%
}%
\SNIP{SIGA-Paper-Statements:thm:sgsi-I1-row+1-0}{%
\isakeywordONE{thm}\isamarkupfalse%
\ sgsi{\isacharunderscore}{\kern0pt}I{\isadigit{1}}{\isacharunderscore}{\kern0pt}row%
\isanewline%
}%
\SNIP{SIGA-Paper-Statements:thm:sgsi-I1-row+1-1}{%
\isa{{\isasymlbrakk}\isaconst{sri{\isacharunderscore}{\kern0pt}host{\isadigit{0}}}\ \isavar{slt}\ \isavar{sR}\ \isavar{E}\ \isavar{ar}\ \isavar{lv}\ \isavar{ante}\ \isavar{X}{\isacharsemicolon}{\kern0pt}\ {\isasymAnd}\isabound{P}\ \isabound{{\isasymGamma}}\ \isabound{c}{\isachardot}{\kern0pt}\ \isaconst{sri{\isacharunderscore}{\kern0pt}tab{\isachardot}{\kern0pt}sgsi{\isacharunderscore}{\kern0pt}ind}\ \isavar{E}\ \isabound{P}\ \isabound{{\isasymGamma}}\ \isabound{c}\ {\isasymLongrightarrow}\ \isavar{X}\ \isabound{P}\ \isabound{{\isasymGamma}}\ \isabound{c}{\isacharsemicolon}{\kern0pt}\ {\isadigit{1}}{\isadigit{0}}\ {\isasymin}\ \isavar{E}{\isacharsemicolon}{\kern0pt}\ \isavar{ar}\ {\isadigit{1}}{\isadigit{0}}\ {\isacharequal}{\kern0pt}\ {\isadigit{1}}{\isacharsemicolon}{\kern0pt}\ {\isasymAnd}\isabound{u}{\isachardot}{\kern0pt}\ \isavar{ante}\ {\isadigit{1}}{\isadigit{0}}\ {\isacharbrackleft}{\kern0pt}\isabound{u}{\isacharbrackright}{\kern0pt}\ {\isacharequal}{\kern0pt}\ \isaconst{sgst{\isacharunderscore}{\kern0pt}ante}\ {\isadigit{1}}{\isadigit{0}}\ {\isacharbrackleft}{\kern0pt}\isabound{u}{\isacharbrackright}{\kern0pt}{\isacharsemicolon}{\kern0pt}\ \isaconst{wfcW}\ {\isacharparenleft}{\kern0pt}\isaconst{wftx}\ \isavar{E}{\isacharparenright}{\kern0pt}\ \isavar{{\isasymDelta}}{\isasymrbrakk}\ {\isasymLongrightarrow}\ \isaconst{prf{\isacharunderscore}{\kern0pt}derives{\isachardot}{\kern0pt}entails}\ {\isacharparenleft}{\kern0pt}\isaconst{sri{\isacharunderscore}{\kern0pt}host{\isachardot}{\kern0pt}sri{\isacharunderscore}{\kern0pt}derives}\ \isavar{E}\ \isavar{ar}\ \isavar{ante}\ \isavar{X}\ {\isacharparenleft}{\kern0pt}{\isasymlambda}{\isacharunderscore}{\kern0pt}\ {\isacharunderscore}{\kern0pt}{\isachardot}{\kern0pt}\ {\isacharbrackleft}{\kern0pt}{\isacharbrackright}{\kern0pt}{\isacharparenright}{\kern0pt}{\isacharparenright}{\kern0pt}\ \isavar{{\isasymDelta}}\ {\isacharparenleft}{\kern0pt}\isaconst{sri{\isacharunderscore}{\kern0pt}F}\ {\isadigit{1}}{\isadigit{0}}\ {\isacharbrackleft}{\kern0pt}\isactrlbold n{\isadigit{1}}{\isacharbrackright}{\kern0pt}\ {\isacharparenleft}{\kern0pt}\isactrlbold {\isadigit{0}}\ \isactrlbold {\isacharequal}{\kern0pt}\ \isactrlbold n{\isadigit{1}}{\isacharparenright}{\kern0pt}{\isacharparenright}{\kern0pt}}%
}%
\SNIP{SIGA-Paper-Statements:thm:sgsi-ext-bot-noE-gen+1-0}{%
\isakeywordONE{thm}\isamarkupfalse%
\ sgsi{\isacharunderscore}{\kern0pt}ext{\isacharunderscore}{\kern0pt}bot{\isacharunderscore}{\kern0pt}noE{\isacharunderscore}{\kern0pt}gen%
\isanewline%
}%
\SNIP{SIGA-Paper-Statements:thm:sgsi-ext-bot-noE-gen+1-1}{%
\isa{{\isasymlbrakk}\isaconst{sri{\isacharunderscore}{\kern0pt}host{\isadigit{0}}}\ \isavar{slt}\ \isavar{sR}\ \isavar{E}\ \isavar{ar}\ \isavar{lv}\ \isavar{ante}\ \isavar{X}{\isacharsemicolon}{\kern0pt}\ {\isasymAnd}\isabound{P}\ \isabound{{\isasymGamma}}\ \isabound{c}{\isachardot}{\kern0pt}\ \isaconst{sri{\isacharunderscore}{\kern0pt}tab{\isachardot}{\kern0pt}sgsi{\isacharunderscore}{\kern0pt}ind}\ \isavar{E}\ \isabound{P}\ \isabound{{\isasymGamma}}\ \isabound{c}\ {\isasymLongrightarrow}\ \isavar{X}\ \isabound{P}\ \isabound{{\isasymGamma}}\ \isabound{c}{\isacharsemicolon}{\kern0pt}\ {\isadigit{1}}{\isadigit{0}}\ {\isasymin}\ \isavar{E}{\isacharsemicolon}{\kern0pt}\ \isavar{ar}\ {\isadigit{1}}{\isadigit{0}}\ {\isacharequal}{\kern0pt}\ {\isadigit{1}}{\isacharsemicolon}{\kern0pt}\ {\isasymAnd}\isabound{u}{\isachardot}{\kern0pt}\ \isavar{ante}\ {\isadigit{1}}{\isadigit{0}}\ {\isacharbrackleft}{\kern0pt}\isabound{u}{\isacharbrackright}{\kern0pt}\ {\isacharequal}{\kern0pt}\ \isaconst{sgst{\isacharunderscore}{\kern0pt}ante}\ {\isadigit{1}}{\isadigit{0}}\ {\isacharbrackleft}{\kern0pt}\isabound{u}{\isacharbrackright}{\kern0pt}{\isasymrbrakk}\ {\isasymLongrightarrow}\ \isaconst{prf{\isacharunderscore}{\kern0pt}derives{\isachardot}{\kern0pt}entails}\ {\isacharparenleft}{\kern0pt}\isaconst{sri{\isacharunderscore}{\kern0pt}host{\isachardot}{\kern0pt}sri{\isacharunderscore}{\kern0pt}derives}\ \isavar{E}\ \isavar{ar}\ \isavar{ante}\ \isavar{X}\ {\isacharparenleft}{\kern0pt}{\isasymlambda}{\isacharunderscore}{\kern0pt}\ {\isacharunderscore}{\kern0pt}{\isachardot}{\kern0pt}\ {\isacharbrackleft}{\kern0pt}{\isacharbrackright}{\kern0pt}{\isacharparenright}{\kern0pt}{\isacharparenright}{\kern0pt}\ {\isasymemptyset}\ {\isacharparenleft}{\kern0pt}\isactrlbold {\isadigit{0}}\ \isactrlbold {\isacharequal}{\kern0pt}\ \isactrlbold n{\isadigit{1}}{\isacharparenright}{\kern0pt}}%
}%
\SNIP{SIGA-Paper-Statements:thm:sgsi-not-admissible-gen+1-0}{%
\isakeywordONE{thm}\isamarkupfalse%
\ sgsi{\isacharunderscore}{\kern0pt}not{\isacharunderscore}{\kern0pt}admissible{\isacharunderscore}{\kern0pt}gen%
\isanewline%
}%
\SNIP{SIGA-Paper-Statements:thm:sgsi-not-admissible-gen+1-1}{%
\isa{{\isasymlbrakk}\isaconst{sri{\isacharunderscore}{\kern0pt}host{\isadigit{0}}}\ \isavar{slt}\ \isavar{sR}\ \isavar{E}\ \isavar{ar}\ \isavar{lv}\ \isavar{ante}\ \isavar{X}{\isacharsemicolon}{\kern0pt}\ {\isadigit{1}}{\isadigit{0}}\ {\isasymin}\ \isavar{E}{\isacharsemicolon}{\kern0pt}\ \isavar{ar}\ {\isadigit{1}}{\isadigit{0}}\ {\isacharequal}{\kern0pt}\ {\isadigit{1}}{\isacharsemicolon}{\kern0pt}\ {\isasymAnd}\isabound{u}{\isachardot}{\kern0pt}\ \isavar{ante}\ {\isadigit{1}}{\isadigit{0}}\ {\isacharbrackleft}{\kern0pt}\isabound{u}{\isacharbrackright}{\kern0pt}\ {\isacharequal}{\kern0pt}\ \isaconst{sgst{\isacharunderscore}{\kern0pt}ante}\ {\isadigit{1}}{\isadigit{0}}\ {\isacharbrackleft}{\kern0pt}\isabound{u}{\isacharbrackright}{\kern0pt}{\isacharsemicolon}{\kern0pt}\ {\isasymnot}\ \isaconst{prf{\isacharunderscore}{\kern0pt}derives{\isachardot}{\kern0pt}entails}\ {\isacharparenleft}{\kern0pt}\isaconst{sri{\isacharunderscore}{\kern0pt}host{\isachardot}{\kern0pt}sri{\isacharunderscore}{\kern0pt}derives}\ \isavar{E}\ \isavar{ar}\ \isavar{ante}\ \isavar{X}\ {\isacharparenleft}{\kern0pt}{\isasymlambda}{\isacharunderscore}{\kern0pt}\ {\isacharunderscore}{\kern0pt}{\isachardot}{\kern0pt}\ {\isacharbrackleft}{\kern0pt}{\isacharbrackright}{\kern0pt}{\isacharparenright}{\kern0pt}{\isacharparenright}{\kern0pt}\ {\isasymemptyset}\ {\isacharparenleft}{\kern0pt}\isactrlbold {\isadigit{0}}\ \isactrlbold {\isacharequal}{\kern0pt}\ \isactrlbold n{\isadigit{1}}{\isacharparenright}{\kern0pt}{\isasymrbrakk}\ {\isasymLongrightarrow}\ \isaconst{prf{\isacharunderscore}{\kern0pt}derives{\isachardot}{\kern0pt}entails}\ {\isacharparenleft}{\kern0pt}\isaconst{sri{\isacharunderscore}{\kern0pt}host{\isachardot}{\kern0pt}sri{\isacharunderscore}{\kern0pt}derives}\ \isavar{E}\ \isavar{ar}\ \isavar{ante}\ \isavar{X}\ {\isacharparenleft}{\kern0pt}{\isasymlambda}{\isacharunderscore}{\kern0pt}\ {\isacharunderscore}{\kern0pt}{\isachardot}{\kern0pt}\ {\isacharbrackleft}{\kern0pt}{\isacharbrackright}{\kern0pt}{\isacharparenright}{\kern0pt}{\isacharparenright}{\kern0pt}\ {\isasymemptyset}\ {\isacharparenleft}{\kern0pt}\isaconst{sri{\isacharunderscore}{\kern0pt}F}\ {\isadigit{1}}{\isadigit{0}}\ {\isacharbrackleft}{\kern0pt}\isactrlbold n{\isadigit{1}}{\isacharbrackright}{\kern0pt}\ {\isacharparenleft}{\kern0pt}\isactrlbold {\isadigit{0}}\ \isactrlbold {\isacharequal}{\kern0pt}\ \isactrlbold n{\isadigit{1}}{\isacharparenright}{\kern0pt}{\isacharparenright}{\kern0pt}\ {\isasymand}\ \isaconst{prf{\isacharunderscore}{\kern0pt}derives{\isachardot}{\kern0pt}entails}\ {\isacharparenleft}{\kern0pt}\isaconst{sri{\isacharunderscore}{\kern0pt}host{\isachardot}{\kern0pt}sri{\isacharunderscore}{\kern0pt}derives}\ \isavar{E}\ \isavar{ar}\ \isavar{ante}\ \isavar{X}\ {\isacharparenleft}{\kern0pt}{\isasymlambda}{\isacharunderscore}{\kern0pt}\ {\isacharunderscore}{\kern0pt}{\isachardot}{\kern0pt}\ {\isacharbrackleft}{\kern0pt}{\isacharbrackright}{\kern0pt}{\isacharparenright}{\kern0pt}{\isacharparenright}{\kern0pt}\ {\isasymemptyset}\ {\isacharparenleft}{\kern0pt}\isactrlbold n{\isadigit{1}}\ \isactrlbold N{\isacharparenright}{\kern0pt}\ {\isasymand}\ \isaconst{prf{\isacharunderscore}{\kern0pt}derives{\isachardot}{\kern0pt}entails}\ {\isacharparenleft}{\kern0pt}\isaconst{sri{\isacharunderscore}{\kern0pt}host{\isachardot}{\kern0pt}sri{\isacharunderscore}{\kern0pt}derives}\ \isavar{E}\ \isavar{ar}\ \isavar{ante}\ \isavar{X}\ {\isacharparenleft}{\kern0pt}{\isasymlambda}{\isacharunderscore}{\kern0pt}\ {\isacharunderscore}{\kern0pt}{\isachardot}{\kern0pt}\ {\isacharbrackleft}{\kern0pt}{\isacharbrackright}{\kern0pt}{\isacharparenright}{\kern0pt}{\isacharparenright}{\kern0pt}\ {\isacharparenleft}{\kern0pt}\isactrlbold v\isactrlsub {\isadigit{0}}\ \isactrlbold N\ {\isasymtriangleright}\ \isactrlbold {\isasymnot}\isaconst{sgsi{\isacharunderscore}{\kern0pt}anteS}\ \isaconst{sgsi{\isacharunderscore}{\kern0pt}S}\ \isactrlbold v\isactrlsub {\isadigit{0}}\ {\isasymtriangleright}\ {\isasymemptyset}{\isacharparenright}{\kern0pt}\ {\isacharparenleft}{\kern0pt}\isaconst{bsub}\ \isactrlbold v\isactrlsub {\isadigit{0}}\ \isaconst{sgsi{\isacharunderscore}{\kern0pt}S}{\isacharparenright}{\kern0pt}\ {\isasymand}\ \isaconst{prf{\isacharunderscore}{\kern0pt}derives{\isachardot}{\kern0pt}entails}\ {\isacharparenleft}{\kern0pt}\isaconst{sri{\isacharunderscore}{\kern0pt}host{\isachardot}{\kern0pt}sri{\isacharunderscore}{\kern0pt}derives}\ \isavar{E}\ \isavar{ar}\ \isavar{ante}\ \isavar{X}\ {\isacharparenleft}{\kern0pt}{\isasymlambda}{\isacharunderscore}{\kern0pt}\ {\isacharunderscore}{\kern0pt}{\isachardot}{\kern0pt}\ {\isacharbrackleft}{\kern0pt}{\isacharbrackright}{\kern0pt}{\isacharparenright}{\kern0pt}{\isacharparenright}{\kern0pt}\ {\isasymemptyset}\ {\isacharparenleft}{\kern0pt}\isactrlbold {\isasymnot}\isaconst{bsub}\ {\isacharparenleft}{\kern0pt}\isactrlbold n{\isadigit{1}}{\isacharparenright}{\kern0pt}\ \isaconst{sgsi{\isacharunderscore}{\kern0pt}S}{\isacharparenright}{\kern0pt}\ {\isasymand}\ {\isasymnot}\ \isaconst{prf{\isacharunderscore}{\kern0pt}derives{\isachardot}{\kern0pt}entails}\ {\isacharparenleft}{\kern0pt}\isaconst{sri{\isacharunderscore}{\kern0pt}host{\isachardot}{\kern0pt}sri{\isacharunderscore}{\kern0pt}derives}\ \isavar{E}\ \isavar{ar}\ \isavar{ante}\ \isavar{X}\ {\isacharparenleft}{\kern0pt}{\isasymlambda}{\isacharunderscore}{\kern0pt}\ {\isacharunderscore}{\kern0pt}{\isachardot}{\kern0pt}\ {\isacharbrackleft}{\kern0pt}{\isacharbrackright}{\kern0pt}{\isacharparenright}{\kern0pt}{\isacharparenright}{\kern0pt}\ {\isasymemptyset}\ {\isacharparenleft}{\kern0pt}\isaconst{bsub}\ {\isacharparenleft}{\kern0pt}\isactrlbold n{\isadigit{1}}{\isacharparenright}{\kern0pt}\ \isaconst{sgsi{\isacharunderscore}{\kern0pt}S}{\isacharparenright}{\kern0pt}}%
}%
\SNIP{SIGA-Paper-Statements:context:sri-host+14-0}{%
\isakeywordONE{context}\isamarkupfalse%
\ sri{\isacharunderscore}{\kern0pt}host%
}%
\SNIP{SIGA-Paper-Statements:thm:sri-empty-derives+1-0}{%
\isakeywordONE{thm}\isamarkupfalse%
\ sri{\isacharunderscore}{\kern0pt}empty{\isacharunderscore}{\kern0pt}derives%
\isanewline%
}%
\SNIP{SIGA-Paper-Statements:thm:sri-empty-derives+1-1}{%
\isa{{\isasymlbrakk}\isaconst{sri{\isacharunderscore}{\kern0pt}host}\ \isavar{slt}\ \isavar{sR}\ \isavar{E}\ \isavar{ar}\ \isavar{lv}\ \isavar{ante}\ \isavar{X}{\isacharsemicolon}{\kern0pt}\ \isavar{E}\ {\isacharequal}{\kern0pt}\ {\isacharbraceleft}{\kern0pt}{\isacharbraceright}{\kern0pt}{\isacharsemicolon}{\kern0pt}\ {\isasymAnd}\isabound{P}\ \isabound{{\isasymGamma}}\ \isabound{c}{\isachardot}{\kern0pt}\ {\isasymnot}\ \isavar{X}\ \isabound{P}\ \isabound{{\isasymGamma}}\ \isabound{c}{\isasymrbrakk}\ {\isasymLongrightarrow}\ \isaconst{sri{\isacharunderscore}{\kern0pt}host{\isachardot}{\kern0pt}sri{\isacharunderscore}{\kern0pt}derives}\ \isavar{E}\ \isavar{ar}\ \isavar{ante}\ \isavar{X}\ \isavar{bnd}\ {\isacharequal}{\kern0pt}\ \isaconst{derives}}%
}%
\SNIP{SIGA-Paper-Statements:thm:sgv-gcalc+1-0}{%
\isakeywordONE{thm}\isamarkupfalse%
\ sgv{\isacharunderscore}{\kern0pt}gcalc%
\isanewline%
}%
\SNIP{SIGA-Paper-Statements:thm:sgv-gcalc+1-1}{%
\isa{\isaconst{sri{\isacharunderscore}{\kern0pt}host}\ \isavar{slt}\ \isavar{sR}\ \isavar{E}\ \isavar{ar}\ \isavar{lv}\ \isavar{ante}\ \isavar{X}\ {\isasymLongrightarrow}\ \isaconst{gcalc}\ {\isacharparenleft}{\kern0pt}\isaconst{sri{\isacharunderscore}{\kern0pt}host{\isachardot}{\kern0pt}sgv{\isacharunderscore}{\kern0pt}entR}\ \isavar{E}\ \isavar{ar}\ \isavar{ante}\ \isavar{X}\ \isavar{bnd}{\isacharparenright}{\kern0pt}}%
}%
\SNIP{SIGA-Paper-Statements:thm:sca-R1-host+1-0}{%
\isakeywordONE{thm}\isamarkupfalse%
\ sca{\isacharunderscore}{\kern0pt}R{\isadigit{1}}{\isacharunderscore}{\kern0pt}host%
\isanewline%
}%
\SNIP{SIGA-Paper-Statements:thm:sca-R1-host+1-1}{%
\isa{{\isasymlbrakk}\isaconst{sri{\isacharunderscore}{\kern0pt}host}\ \isavar{slt}\ \isavar{sR}\ \isavar{E}\ \isavar{ar}\ \isavar{lv}\ \isavar{ante}\ \isavar{X}{\isacharsemicolon}{\kern0pt}\ \isaconst{prf{\isacharunderscore}{\kern0pt}derives{\isachardot}{\kern0pt}entails}\ {\isacharparenleft}{\kern0pt}\isaconst{sri{\isacharunderscore}{\kern0pt}host{\isachardot}{\kern0pt}sri{\isacharunderscore}{\kern0pt}derives}\ \isavar{E}\ \isavar{ar}\ \isavar{ante}\ \isavar{X}\ \isavar{bnd}{\isacharparenright}{\kern0pt}\ \isavar{{\isasymDelta}}\ {\isacharparenleft}{\kern0pt}\isavar{t}\ \isactrlbold N{\isacharparenright}{\kern0pt}{\isacharsemicolon}{\kern0pt}\ \isaconst{prf{\isacharunderscore}{\kern0pt}derives{\isachardot}{\kern0pt}entails}\ {\isacharparenleft}{\kern0pt}\isaconst{sri{\isacharunderscore}{\kern0pt}host{\isachardot}{\kern0pt}sri{\isacharunderscore}{\kern0pt}derives}\ \isavar{E}\ \isavar{ar}\ \isavar{ante}\ \isavar{X}\ \isavar{bnd}{\isacharparenright}{\kern0pt}\ \isavar{{\isasymDelta}}\ {\isacharparenleft}{\kern0pt}\isactrlbold {\isasymnot}\isavar{t}\ \isactrlbold {\isacharequal}{\kern0pt}\ \isactrlbold {\isadigit{0}}{\isacharparenright}{\kern0pt}{\isasymrbrakk}\ {\isasymLongrightarrow}\ \isaconst{prf{\isacharunderscore}{\kern0pt}derives{\isachardot}{\kern0pt}entails}\ {\isacharparenleft}{\kern0pt}\isaconst{sri{\isacharunderscore}{\kern0pt}host{\isachardot}{\kern0pt}sri{\isacharunderscore}{\kern0pt}derives}\ \isavar{E}\ \isavar{ar}\ \isavar{ante}\ \isavar{X}\ \isavar{bnd}{\isacharparenright}{\kern0pt}\ \isavar{{\isasymDelta}}\ {\isacharparenleft}{\kern0pt}\isaconst{sca{\isacharunderscore}{\kern0pt}Q}\ \isactrlbold {\isasymcdot}\ {\isacharparenleft}{\kern0pt}\isactrlbold S\ \isavar{t}{\isacharparenright}{\kern0pt}\ \isactrlbold {\isasymcdot}\ \isavar{t}{\isacharparenright}{\kern0pt}}%
}%
\SNIP{SIGA-Paper-Statements:thm:sca-R2-host+1-0}{%
\isakeywordONE{thm}\isamarkupfalse%
\ sca{\isacharunderscore}{\kern0pt}R{\isadigit{2}}{\isacharunderscore}{\kern0pt}host%
\isanewline%
}%
\SNIP{SIGA-Paper-Statements:thm:sca-R2-host+1-1}{%
\isa{{\isasymlbrakk}\isaconst{sri{\isacharunderscore}{\kern0pt}host}\ \isavar{slt}\ \isavar{sR}\ \isavar{E}\ \isavar{ar}\ \isavar{lv}\ \isavar{ante}\ \isavar{X}{\isacharsemicolon}{\kern0pt}\ \isaconst{prf{\isacharunderscore}{\kern0pt}derives{\isachardot}{\kern0pt}entails}\ {\isacharparenleft}{\kern0pt}\isaconst{sri{\isacharunderscore}{\kern0pt}host{\isachardot}{\kern0pt}sri{\isacharunderscore}{\kern0pt}derives}\ \isavar{E}\ \isavar{ar}\ \isavar{ante}\ \isavar{X}\ \isavar{bnd}{\isacharparenright}{\kern0pt}\ \isavar{{\isasymDelta}}\ {\isacharparenleft}{\kern0pt}\isactrlbold {\isasymnot}\isaconst{sca{\isacharunderscore}{\kern0pt}Q}\ \isactrlbold {\isasymcdot}\ \isavar{y}\ \isactrlbold {\isasymcdot}\ \isavar{t}{\isacharparenright}{\kern0pt}{\isacharsemicolon}{\kern0pt}\ \isaconst{prf{\isacharunderscore}{\kern0pt}derives{\isachardot}{\kern0pt}entails}\ {\isacharparenleft}{\kern0pt}\isaconst{sri{\isacharunderscore}{\kern0pt}host{\isachardot}{\kern0pt}sri{\isacharunderscore}{\kern0pt}derives}\ \isavar{E}\ \isavar{ar}\ \isavar{ante}\ \isavar{X}\ \isavar{bnd}{\isacharparenright}{\kern0pt}\ \isavar{{\isasymDelta}}\ {\isacharparenleft}{\kern0pt}\isactrlbold {\isasymnot}\isavar{t}\ \isactrlbold {\isacharequal}{\kern0pt}\ \isactrlbold {\isadigit{0}}{\isacharparenright}{\kern0pt}{\isacharsemicolon}{\kern0pt}\ \isaconst{prf{\isacharunderscore}{\kern0pt}derives{\isachardot}{\kern0pt}entails}\ {\isacharparenleft}{\kern0pt}\isaconst{sri{\isacharunderscore}{\kern0pt}host{\isachardot}{\kern0pt}sri{\isacharunderscore}{\kern0pt}derives}\ \isavar{E}\ \isavar{ar}\ \isavar{ante}\ \isavar{X}\ \isavar{bnd}{\isacharparenright}{\kern0pt}\ \isavar{{\isasymDelta}}\ {\isacharparenleft}{\kern0pt}\isavar{t}\ \isactrlbold N{\isacharparenright}{\kern0pt}{\isacharsemicolon}{\kern0pt}\ \isaconst{prf{\isacharunderscore}{\kern0pt}derives{\isachardot}{\kern0pt}entails}\ {\isacharparenleft}{\kern0pt}\isaconst{sri{\isacharunderscore}{\kern0pt}host{\isachardot}{\kern0pt}sri{\isacharunderscore}{\kern0pt}derives}\ \isavar{E}\ \isavar{ar}\ \isavar{ante}\ \isavar{X}\ \isavar{bnd}{\isacharparenright}{\kern0pt}\ \isavar{{\isasymDelta}}\ {\isacharparenleft}{\kern0pt}\isavar{y}\ \isactrlbold N{\isacharparenright}{\kern0pt}{\isasymrbrakk}\ {\isasymLongrightarrow}\ \isaconst{prf{\isacharunderscore}{\kern0pt}derives{\isachardot}{\kern0pt}entails}\ {\isacharparenleft}{\kern0pt}\isaconst{sri{\isacharunderscore}{\kern0pt}host{\isachardot}{\kern0pt}sri{\isacharunderscore}{\kern0pt}derives}\ \isavar{E}\ \isavar{ar}\ \isavar{ante}\ \isavar{X}\ \isavar{bnd}{\isacharparenright}{\kern0pt}\ \isavar{{\isasymDelta}}\ {\isacharparenleft}{\kern0pt}\isactrlbold {\isasymnot}\isaconst{sca{\isacharunderscore}{\kern0pt}Q}\ \isactrlbold {\isasymcdot}\ \isavar{y}\ \isactrlbold {\isasymcdot}\ {\isacharparenleft}{\kern0pt}\isactrlbold S\ \isavar{t}{\isacharparenright}{\kern0pt}{\isacharparenright}{\kern0pt}}%
}%
\SNIP{SIGA-Paper-Statements:thm:sri-ir-E+1-0}{%
\isakeywordONE{thm}\isamarkupfalse%
\ sri{\isacharunderscore}{\kern0pt}ir{\isacharunderscore}{\kern0pt}E%
\isanewline%
}%
\SNIP{SIGA-Paper-Statements:thm:sri-ir-E+1-1}{%
\isa{{\isasymlbrakk}\isaconst{sri{\isacharunderscore}{\kern0pt}host}\ \isavar{slt}\ \isavar{sR}\ \isavar{E}\ \isavar{ar}\ \isavar{lv}\ \isavar{ante}\ \isavar{X}{\isacharsemicolon}{\kern0pt}\ \isavar{k}\ {\isasymin}\ \isavar{E}{\isacharsemicolon}{\kern0pt}\ \isaconst{length}\ \isavar{ts}\ {\isacharequal}{\kern0pt}\ \isavar{ar}\ \isavar{k}{\isacharsemicolon}{\kern0pt}\ \isaconst{prf{\isacharunderscore}{\kern0pt}derives{\isachardot}{\kern0pt}entails}\ {\isacharparenleft}{\kern0pt}\isaconst{sri{\isacharunderscore}{\kern0pt}host{\isachardot}{\kern0pt}sri{\isacharunderscore}{\kern0pt}derives}\ \isavar{E}\ \isavar{ar}\ \isavar{ante}\ \isavar{X}\ \isavar{bnd}{\isacharparenright}{\kern0pt}\ \isavar{{\isasymGamma}}\ {\isacharparenleft}{\kern0pt}\isaconst{sri{\isacharunderscore}{\kern0pt}F}\ \isavar{k}\ \isavar{ts}\ \isavar{b}{\isacharparenright}{\kern0pt}{\isacharsemicolon}{\kern0pt}\ \isaconst{prf{\isacharunderscore}{\kern0pt}derives{\isachardot}{\kern0pt}entails}\ {\isacharparenleft}{\kern0pt}\isaconst{sri{\isacharunderscore}{\kern0pt}host{\isachardot}{\kern0pt}sri{\isacharunderscore}{\kern0pt}derives}\ \isavar{E}\ \isavar{ar}\ \isavar{ante}\ \isavar{X}\ \isavar{bnd}{\isacharparenright}{\kern0pt}\ \isavar{{\isasymGamma}}\ {\isacharparenleft}{\kern0pt}\isavar{ante}\ \isavar{k}\ \isavar{ts}{\isacharparenright}{\kern0pt}{\isasymrbrakk}\ {\isasymLongrightarrow}\ \isaconst{prf{\isacharunderscore}{\kern0pt}derives{\isachardot}{\kern0pt}entails}\ {\isacharparenleft}{\kern0pt}\isaconst{sri{\isacharunderscore}{\kern0pt}host{\isachardot}{\kern0pt}sri{\isacharunderscore}{\kern0pt}derives}\ \isavar{E}\ \isavar{ar}\ \isavar{ante}\ \isavar{X}\ \isavar{bnd}{\isacharparenright}{\kern0pt}\ \isavar{{\isasymGamma}}\ \isavar{b}}%
}%
\SNIP{SIGA-Paper-Statements:thm:sdt-host-into+1-0}{%
\isakeywordONE{thm}\isamarkupfalse%
\ sdt{\isacharunderscore}{\kern0pt}host{\isacharunderscore}{\kern0pt}into%
\isanewline%
}%
\SNIP{SIGA-Paper-Statements:thm:sdt-host-into+1-1}{%
\isa{{\isasymlbrakk}\isaconst{sri{\isacharunderscore}{\kern0pt}host}\ \isavar{slt}\ \isavar{sR}\ \isavar{E}\ \isavar{ar}\ \isavar{lv}\ \isavar{ante}\ \isavar{X}{\isacharsemicolon}{\kern0pt}\ \isaconst{gcalc{\isacharunderscore}{\kern0pt}sig{\isacharunderscore}{\kern0pt}nind}\ {\isacharparenleft}{\kern0pt}\isaconst{wftx}\ \isavar{E}{\isacharparenright}{\kern0pt}\ {\isacharparenleft}{\kern0pt}\isaconst{hstepx}\ \isavar{E}{\isacharparenright}{\kern0pt}\ \isavar{J}{\isacharsemicolon}{\kern0pt}\ {\isasymAnd}\isabound{H}\ \isabound{k}\ \isabound{ts}\ \isabound{b}{\isachardot}{\kern0pt}\ {\isasymlbrakk}\isabound{k}\ {\isasymin}\ \isavar{E}{\isacharsemicolon}{\kern0pt}\ \isaconst{length}\ \isabound{ts}\ {\isacharequal}{\kern0pt}\ \isavar{ar}\ \isabound{k}{\isacharsemicolon}{\kern0pt}\ \isaconst{wftx}\ \isavar{E}\ {\isacharparenleft}{\kern0pt}\isaconst{sri{\isacharunderscore}{\kern0pt}F}\ \isabound{k}\ \isabound{ts}\ \isabound{b}{\isacharparenright}{\kern0pt}{\isacharsemicolon}{\kern0pt}\ {\isasymforall}\isabound{t}{\isasymin}\isaconst{set}\ \isabound{ts}{\isachardot}{\kern0pt}\ \isavar{J}\ \isabound{H}\ {\isacharparenleft}{\kern0pt}\isabound{t}\ \isactrlbold N{\isacharparenright}{\kern0pt}{\isacharsemicolon}{\kern0pt}\ \isavar{J}\ {\isacharparenleft}{\kern0pt}\isavar{ante}\ \isabound{k}\ \isabound{ts}\ {\isasymtriangleright}\ \isabound{H}{\isacharparenright}{\kern0pt}\ \isabound{b}{\isasymrbrakk}\ {\isasymLongrightarrow}\ \isavar{J}\ \isabound{H}\ {\isacharparenleft}{\kern0pt}\isaconst{sri{\isacharunderscore}{\kern0pt}F}\ \isabound{k}\ \isabound{ts}\ \isabound{b}{\isacharparenright}{\kern0pt}{\isacharsemicolon}{\kern0pt}\ {\isasymAnd}\isabound{H}\ \isabound{k}\ \isabound{ts}\ \isabound{b}{\isachardot}{\kern0pt}\ {\isasymlbrakk}\isabound{k}\ {\isasymin}\ \isavar{E}{\isacharsemicolon}{\kern0pt}\ \isaconst{length}\ \isabound{ts}\ {\isacharequal}{\kern0pt}\ \isavar{ar}\ \isabound{k}{\isacharsemicolon}{\kern0pt}\ \isaconst{wftx}\ \isavar{E}\ {\isacharparenleft}{\kern0pt}\isaconst{sri{\isacharunderscore}{\kern0pt}F}\ \isabound{k}\ \isabound{ts}\ \isabound{b}{\isacharparenright}{\kern0pt}{\isacharsemicolon}{\kern0pt}\ \isavar{J}\ \isabound{H}\ {\isacharparenleft}{\kern0pt}\isaconst{sri{\isacharunderscore}{\kern0pt}F}\ \isabound{k}\ \isabound{ts}\ \isabound{b}{\isacharparenright}{\kern0pt}{\isacharsemicolon}{\kern0pt}\ \isavar{J}\ \isabound{H}\ {\isacharparenleft}{\kern0pt}\isavar{ante}\ \isabound{k}\ \isabound{ts}{\isacharparenright}{\kern0pt}{\isasymrbrakk}\ {\isasymLongrightarrow}\ \isavar{J}\ \isabound{H}\ \isabound{b}{\isacharsemicolon}{\kern0pt}\ {\isasymAnd}\isabound{P}\ \isabound{H}\ \isabound{c}{\isachardot}{\kern0pt}\ {\isasymlbrakk}\isavar{X}\ \isabound{P}\ \isabound{H}\ \isabound{c}{\isacharsemicolon}{\kern0pt}\ \isaconst{prf{\isacharunderscore}{\kern0pt}derives{\isachardot}{\kern0pt}valid}\ {\isacharparenleft}{\kern0pt}\isaconst{sri{\isacharunderscore}{\kern0pt}host{\isachardot}{\kern0pt}sri{\isacharunderscore}{\kern0pt}derives}\ \isavar{E}\ \isavar{ar}\ \isavar{ante}\ \isavar{X}\ \isavar{bnd}{\isacharparenright}{\kern0pt}\ \isabound{P}{\isacharsemicolon}{\kern0pt}\ {\isasymAnd}\isabound{H{\isacharprime}{\kern0pt}}\ \isabound{c{\isacharprime}{\kern0pt}}{\isachardot}{\kern0pt}\ \isabound{P}\ {\isasymC}{\isasymlbrakk}\isabound{H{\isacharprime}{\kern0pt}}\ {\isasymturnstile}\ \isabound{c{\isacharprime}{\kern0pt}}{\isasymrbrakk}\ {\isasymLongrightarrow}\ \isavar{J}\ \isabound{H{\isacharprime}{\kern0pt}}\ \isabound{c{\isacharprime}{\kern0pt}}{\isasymrbrakk}\ {\isasymLongrightarrow}\ \isavar{J}\ \isabound{H}\ \isabound{c}{\isacharsemicolon}{\kern0pt}\ \isaconst{prf{\isacharunderscore}{\kern0pt}derives{\isachardot}{\kern0pt}valid}\ {\isacharparenleft}{\kern0pt}\isaconst{sri{\isacharunderscore}{\kern0pt}host{\isachardot}{\kern0pt}sri{\isacharunderscore}{\kern0pt}derives}\ \isavar{E}\ \isavar{ar}\ \isavar{ante}\ \isavar{X}\ \isavar{bnd}{\isacharparenright}{\kern0pt}\ \isavar{P}{\isacharsemicolon}{\kern0pt}\ \isavar{P}\ {\isasymC}{\isasymlbrakk}\isavar{H}\ {\isasymturnstile}\ \isavar{c}{\isasymrbrakk}{\isasymrbrakk}\ {\isasymLongrightarrow}\ \isavar{J}\ \isavar{H}\ \isavar{c}}%
}%
\SNIP{SIGA-Paper-Statements:thm:hg2-filt-strip+1-0}{%
\isakeywordONE{thm}\isamarkupfalse%
\ hg{\isadigit{2}}{\isacharunderscore}{\kern0pt}filt{\isacharunderscore}{\kern0pt}strip%
\isanewline%
}%
\SNIP{SIGA-Paper-Statements:thm:hg2-filt-strip+1-1}{%
\isa{\isaconst{sri{\isacharunderscore}{\kern0pt}host}\ \isavar{slt}\ \isavar{sR}\ \isavar{E}\ \isavar{ar}\ \isavar{lv}\ \isavar{ante}\ \isavar{X}\ {\isasymLongrightarrow}\ \isaconst{gcalc{\isacharunderscore}{\kern0pt}strip}\ {\isacharparenleft}{\kern0pt}{\isasymlambda}\isabound{{\isasymGamma}}{\isachardot}{\kern0pt}\ \isaconst{sri{\isacharunderscore}{\kern0pt}host{\isachardot}{\kern0pt}sgv{\isacharunderscore}{\kern0pt}entR}\ \isavar{E}\ \isavar{ar}\ \isavar{ante}\ \isavar{X}\ \isavar{bnd}\ {\isacharparenleft}{\kern0pt}\isaconst{ffilter}\ \isaconst{wft}\ \isabound{{\isasymGamma}}{\isacharparenright}{\kern0pt}{\isacharparenright}{\kern0pt}}%
}%
\SNIP{SIGA-Paper-Statements:thm:hg2-filt-le+1-0}{%
\isakeywordONE{thm}\isamarkupfalse%
\ hg{\isadigit{2}}{\isacharunderscore}{\kern0pt}filt{\isacharunderscore}{\kern0pt}le%
\isanewline%
}%
\SNIP{SIGA-Paper-Statements:thm:hg2-filt-le+1-1}{%
\isa{{\isasymlbrakk}\isaconst{sri{\isacharunderscore}{\kern0pt}host}\ \isavar{slt}\ \isavar{sR}\ \isavar{E}\ \isavar{ar}\ \isavar{lv}\ \isavar{ante}\ \isavar{X}{\isacharsemicolon}{\kern0pt}\ \isaconst{sri{\isacharunderscore}{\kern0pt}host{\isachardot}{\kern0pt}sgv{\isacharunderscore}{\kern0pt}entR}\ \isavar{E}\ \isavar{ar}\ \isavar{ante}\ \isavar{X}\ \isavar{bnd}\ {\isacharparenleft}{\kern0pt}\isaconst{ffilter}\ \isaconst{wft}\ \isavar{{\isasymGamma}}{\isacharparenright}{\kern0pt}\ \isavar{c}{\isasymrbrakk}\ {\isasymLongrightarrow}\ \isaconst{prf{\isacharunderscore}{\kern0pt}derives{\isachardot}{\kern0pt}entails}\ {\isacharparenleft}{\kern0pt}\isaconst{sri{\isacharunderscore}{\kern0pt}host{\isachardot}{\kern0pt}sri{\isacharunderscore}{\kern0pt}derives}\ \isavar{E}\ \isavar{ar}\ \isavar{ante}\ \isavar{X}\ \isavar{bnd}{\isacharparenright}{\kern0pt}\ \isavar{{\isasymGamma}}\ \isavar{c}\ {\isasymand}\ \isaconst{wft}\ \isavar{c}}%
}%
\SNIP{SIGA-Paper-Statements:thm:hg2-filt-empty+1-0}{%
\isakeywordONE{thm}\isamarkupfalse%
\ hg{\isadigit{2}}{\isacharunderscore}{\kern0pt}filt{\isacharunderscore}{\kern0pt}empty%
\isanewline%
}%
\SNIP{SIGA-Paper-Statements:thm:hg2-filt-empty+1-1}{%
\isa{\isaconst{sri{\isacharunderscore}{\kern0pt}host}\ \isavar{slt}\ \isavar{sR}\ \isavar{E}\ \isavar{ar}\ \isavar{lv}\ \isavar{ante}\ \isavar{X}\ {\isasymLongrightarrow}\ \isaconst{sri{\isacharunderscore}{\kern0pt}host{\isachardot}{\kern0pt}sgv{\isacharunderscore}{\kern0pt}entR}\ \isavar{E}\ \isavar{ar}\ \isavar{ante}\ \isavar{X}\ \isavar{bnd}\ {\isacharparenleft}{\kern0pt}\isaconst{ffilter}\ \isaconst{wft}\ {\isasymemptyset}{\isacharparenright}{\kern0pt}\ \isavar{c}\ {\isacharequal}{\kern0pt}\ {\isacharparenleft}{\kern0pt}\isaconst{prf{\isacharunderscore}{\kern0pt}derives{\isachardot}{\kern0pt}entails}\ {\isacharparenleft}{\kern0pt}\isaconst{sri{\isacharunderscore}{\kern0pt}host{\isachardot}{\kern0pt}sri{\isacharunderscore}{\kern0pt}derives}\ \isavar{E}\ \isavar{ar}\ \isavar{ante}\ \isavar{X}\ \isavar{bnd}{\isacharparenright}{\kern0pt}\ {\isasymemptyset}\ \isavar{c}\ {\isasymand}\ \isaconst{wft}\ \isavar{c}{\isacharparenright}{\kern0pt}}%
}%
\SNIP{SIGA-Paper-Statements:thm:hg2-filt-prf+1-0}{%
\isakeywordONE{thm}\isamarkupfalse%
\ hg{\isadigit{2}}{\isacharunderscore}{\kern0pt}filt{\isacharunderscore}{\kern0pt}prf%
\isanewline%
}%
\SNIP{SIGA-Paper-Statements:thm:hg2-filt-prf+1-1}{%
\isa{{\isasymlbrakk}\isaconst{sri{\isacharunderscore}{\kern0pt}host}\ \isavar{slt}\ \isavar{sR}\ \isavar{E}\ \isavar{ar}\ \isavar{lv}\ \isavar{ante}\ \isavar{X}{\isacharsemicolon}{\kern0pt}\ \isaconst{sri{\isacharunderscore}{\kern0pt}host{\isachardot}{\kern0pt}sgv{\isacharunderscore}{\kern0pt}entR}\ \isavar{E}\ \isavar{ar}\ \isavar{ante}\ \isavar{X}\ \isavar{bnd}\ {\isacharparenleft}{\kern0pt}\isaconst{ffilter}\ \isaconst{wft}\ \isavar{{\isasymGamma}}{\isacharparenright}{\kern0pt}\ \isavar{c}{\isasymrbrakk}\ {\isasymLongrightarrow}\ {\isasymexists}\isabound{Q}{\isachardot}{\kern0pt}\ \isaconst{prf{\isacharunderscore}{\kern0pt}derives{\isachardot}{\kern0pt}proves}\ {\isacharparenleft}{\kern0pt}\isaconst{sri{\isacharunderscore}{\kern0pt}host{\isachardot}{\kern0pt}sri{\isacharunderscore}{\kern0pt}derives}\ \isavar{E}\ \isavar{ar}\ \isavar{ante}\ \isavar{X}\ \isavar{bnd}{\isacharparenright}{\kern0pt}\ \isabound{Q}\ \isavar{{\isasymGamma}}\ \isavar{c}}%
}%
\SNIP{SIGA-Paper-Statements:thm:c3x-entB-bnd-mono+1-0}{%
\isakeywordONE{thm}\isamarkupfalse%
\ c{\isadigit{3}}x{\isacharunderscore}{\kern0pt}entB{\isacharunderscore}{\kern0pt}bnd{\isacharunderscore}{\kern0pt}mono%
\isanewline%
}%
\SNIP{SIGA-Paper-Statements:thm:c3x-entB-bnd-mono+1-1}{%
\isa{{\isasymlbrakk}\isaconst{sri{\isacharunderscore}{\kern0pt}host}\ \isavar{slt}\ \isavar{sR}\ \isavar{E}\ \isavar{ar}\ \isavar{lv}\ \isavar{ante}\ \isavar{X}{\isacharsemicolon}{\kern0pt}\ {\isasymAnd}\isabound{k}\ \isabound{ts}\ \isabound{{\isasymphi}}\ \isabound{{\isasymGamma}}{\isachardot}{\kern0pt}\ {\isasymlbrakk}\isabound{k}\ {\isasymin}\ \isavar{E}{\isacharsemicolon}{\kern0pt}\ \isaconst{length}\ \isabound{ts}\ {\isacharequal}{\kern0pt}\ \isavar{ar}\ \isabound{k}{\isacharsemicolon}{\kern0pt}\ {\isasymforall}\isabound{t}{\isasymin}\isaconst{set}\ \isabound{ts}{\isachardot}{\kern0pt}\ \isaconst{prf{\isacharunderscore}{\kern0pt}derives{\isachardot}{\kern0pt}entails}\ {\isacharparenleft}{\kern0pt}\isaconst{sri{\isacharunderscore}{\kern0pt}host{\isachardot}{\kern0pt}sri{\isacharunderscore}{\kern0pt}derives}\ \isavar{E}\ \isavar{ar}\ \isavar{ante}\ \isavar{X}\ \isavar{bnd{\isadigit{2}}{\isachardot}{\kern0pt}{\isadigit{0}}}{\isacharparenright}{\kern0pt}\ \isabound{{\isasymGamma}}\ {\isacharparenleft}{\kern0pt}\isabound{t}\ \isactrlbold N{\isacharparenright}{\kern0pt}{\isacharsemicolon}{\kern0pt}\ {\isasymforall}\isabound{{\isasympsi}}{\isasymin}\isaconst{set}\ {\isacharparenleft}{\kern0pt}\isavar{bnd{\isadigit{1}}{\isachardot}{\kern0pt}{\isadigit{0}}}\ \isabound{k}\ \isabound{ts}{\isacharparenright}{\kern0pt}{\isachardot}{\kern0pt}\ \isaconst{prf{\isacharunderscore}{\kern0pt}derives{\isachardot}{\kern0pt}entails}\ {\isacharparenleft}{\kern0pt}\isaconst{sri{\isacharunderscore}{\kern0pt}host{\isachardot}{\kern0pt}sri{\isacharunderscore}{\kern0pt}derives}\ \isavar{E}\ \isavar{ar}\ \isavar{ante}\ \isavar{X}\ \isavar{bnd{\isadigit{2}}{\isachardot}{\kern0pt}{\isadigit{0}}}{\isacharparenright}{\kern0pt}\ \isabound{{\isasymGamma}}\ \isabound{{\isasympsi}}{\isacharsemicolon}{\kern0pt}\ \isabound{{\isasymphi}}\ {\isasymin}\ \isaconst{set}\ {\isacharparenleft}{\kern0pt}\isavar{bnd{\isadigit{2}}{\isachardot}{\kern0pt}{\isadigit{0}}}\ \isabound{k}\ \isabound{ts}{\isacharparenright}{\kern0pt}{\isasymrbrakk}\ {\isasymLongrightarrow}\ \isaconst{prf{\isacharunderscore}{\kern0pt}derives{\isachardot}{\kern0pt}entails}\ {\isacharparenleft}{\kern0pt}\isaconst{sri{\isacharunderscore}{\kern0pt}host{\isachardot}{\kern0pt}sri{\isacharunderscore}{\kern0pt}derives}\ \isavar{E}\ \isavar{ar}\ \isavar{ante}\ \isavar{X}\ \isavar{bnd{\isadigit{2}}{\isachardot}{\kern0pt}{\isadigit{0}}}{\isacharparenright}{\kern0pt}\ \isabound{{\isasymGamma}}\ \isabound{{\isasymphi}}{\isacharsemicolon}{\kern0pt}\ \isaconst{prf{\isacharunderscore}{\kern0pt}derives{\isachardot}{\kern0pt}entails}\ {\isacharparenleft}{\kern0pt}\isaconst{sri{\isacharunderscore}{\kern0pt}host{\isachardot}{\kern0pt}sri{\isacharunderscore}{\kern0pt}derives}\ \isavar{E}\ \isavar{ar}\ \isavar{ante}\ \isavar{X}\ \isavar{bnd{\isadigit{1}}{\isachardot}{\kern0pt}{\isadigit{0}}}{\isacharparenright}{\kern0pt}\ \isavar{{\isasymGamma}}\ \isavar{c}{\isasymrbrakk}\ {\isasymLongrightarrow}\ \isaconst{prf{\isacharunderscore}{\kern0pt}derives{\isachardot}{\kern0pt}entails}\ {\isacharparenleft}{\kern0pt}\isaconst{sri{\isacharunderscore}{\kern0pt}host{\isachardot}{\kern0pt}sri{\isacharunderscore}{\kern0pt}derives}\ \isavar{E}\ \isavar{ar}\ \isavar{ante}\ \isavar{X}\ \isavar{bnd{\isadigit{2}}{\isachardot}{\kern0pt}{\isadigit{0}}}{\isacharparenright}{\kern0pt}\ \isavar{{\isasymGamma}}\ \isavar{c}}%
}%
\SNIP{SIGA-Paper-Statements:thm:sri-derivesB-sub+1-0}{%
\isakeywordONE{thm}\isamarkupfalse%
\ sri{\isacharunderscore}{\kern0pt}derivesB{\isacharunderscore}{\kern0pt}sub%
\isanewline%
}%
\SNIP{SIGA-Paper-Statements:thm:sri-derivesB-sub+1-1}{%
\isa{{\isasymlbrakk}\isaconst{sri{\isacharunderscore}{\kern0pt}host}\ \isavar{slt}\ \isavar{sR}\ \isavar{E}\ \isavar{ar}\ \isavar{lv}\ \isavar{ante}\ \isavar{X}{\isacharsemicolon}{\kern0pt}\ \isaconst{sri{\isacharunderscore}{\kern0pt}host{\isachardot}{\kern0pt}sri{\isacharunderscore}{\kern0pt}derives}\ \isavar{E}\ \isavar{ar}\ \isavar{ante}\ \isavar{X}\ \isavar{b}\ \isavar{P}\ \isavar{{\isasymGamma}}\ \isavar{c}{\isasymrbrakk}\ {\isasymLongrightarrow}\ \isaconst{sri{\isacharunderscore}{\kern0pt}host{\isachardot}{\kern0pt}sri{\isacharunderscore}{\kern0pt}derives}\ \isavar{E}\ \isavar{ar}\ \isavar{ante}\ \isavar{X}\ {\isacharparenleft}{\kern0pt}{\isasymlambda}{\isacharunderscore}{\kern0pt}\ {\isacharunderscore}{\kern0pt}{\isachardot}{\kern0pt}\ {\isacharbrackleft}{\kern0pt}{\isacharbrackright}{\kern0pt}{\isacharparenright}{\kern0pt}\ \isavar{P}\ \isavar{{\isasymGamma}}\ \isavar{c}}%
}%
\SNIP{SIGA-Paper-Statements:context:sgf-host+10-0}{%
\isakeywordONE{context}\isamarkupfalse%
\ sgf{\isacharunderscore}{\kern0pt}host%
}%
\SNIP{SIGA-Paper-Statements:thm:sgv-e0-pos+1-0}{%
\isakeywordONE{thm}\isamarkupfalse%
\ sgv{\isacharunderscore}{\kern0pt}e{\isadigit{0}}{\isacharunderscore}{\kern0pt}pos%
\isanewline%
}%
\SNIP{SIGA-Paper-Statements:thm:sgv-e0-pos+1-1}{%
\isa{{\isasymlbrakk}\isaconst{sgf{\isacharunderscore}{\kern0pt}host}\ \isavar{slt}\ \isavar{sR}\ \isavar{E}\ \isavar{ar}\ \isavar{lv}\ \isavar{ante}{\isacharsemicolon}{\kern0pt}\ \isavar{E}\ {\isacharequal}{\kern0pt}\ {\isacharbraceleft}{\kern0pt}{\isacharbraceright}{\kern0pt}{\isacharsemicolon}{\kern0pt}\ \isaconst{sri{\isacharunderscore}{\kern0pt}tab{\isachardot}{\kern0pt}sgf{\isacharunderscore}{\kern0pt}pos}\ \isavar{E}\ \isavar{ar}\ \isavar{k}\ \isavar{t}{\isasymrbrakk}\ {\isasymLongrightarrow}\ \isaconst{sgf{\isacharunderscore}{\kern0pt}iga{\isacharunderscore}{\kern0pt}pos}\ \isavar{k}\ \isavar{t}\isasep\isanewline
}%
\SNIP{SIGA-Paper-Statements:thm:sgv-e0-pos+1-2}{%
{\isasymlbrakk}\isaconst{sgf{\isacharunderscore}{\kern0pt}host}\ \isavar{slt}\ \isavar{sR}\ \isavar{E}\ \isavar{ar}\ \isavar{lv}\ \isavar{ante}{\isacharsemicolon}{\kern0pt}\ \isavar{E}\ {\isacharequal}{\kern0pt}\ {\isacharbraceleft}{\kern0pt}{\isacharbraceright}{\kern0pt}{\isacharsemicolon}{\kern0pt}\ \isaconst{sri{\isacharunderscore}{\kern0pt}tab{\isachardot}{\kern0pt}sgf{\isacharunderscore}{\kern0pt}neg}\ \isavar{E}\ \isavar{ar}\ \isavar{k}\ \isavar{t}{\isasymrbrakk}\ {\isasymLongrightarrow}\ \isaconst{sgf{\isacharunderscore}{\kern0pt}iga{\isacharunderscore}{\kern0pt}neg}\ \isavar{k}\ \isavar{t}}%
}%
\SNIP{SIGA-Paper-Statements:thm:sgv-e0-step-gi+1-0}{%
\isakeywordONE{thm}\isamarkupfalse%
\ sgv{\isacharunderscore}{\kern0pt}e{\isadigit{0}}{\isacharunderscore}{\kern0pt}step{\isacharunderscore}{\kern0pt}gi%
\isanewline%
}%
\SNIP{SIGA-Paper-Statements:thm:sgv-e0-step-gi+1-1}{%
\isa{{\isasymlbrakk}\isaconst{sgf{\isacharunderscore}{\kern0pt}host}\ \isavar{slt}\ \isavar{sR}\ \isavar{E}\ \isavar{ar}\ \isavar{lv}\ \isavar{ante}{\isacharsemicolon}{\kern0pt}\ \isavar{E}\ {\isacharequal}{\kern0pt}\ {\isacharbraceleft}{\kern0pt}{\isacharbraceright}{\kern0pt}{\isacharsemicolon}{\kern0pt}\ \isaconst{sri{\isacharunderscore}{\kern0pt}host{\isachardot}{\kern0pt}sri{\isacharunderscore}{\kern0pt}derives}\ \isavar{E}\ \isavar{ar}\ \isavar{ante}\ {\isacharparenleft}{\kern0pt}\isaconst{sri{\isacharunderscore}{\kern0pt}tab{\isachardot}{\kern0pt}sgf{\isacharunderscore}{\kern0pt}gfix}\ \isavar{E}\ \isavar{ar}{\isacharparenright}{\kern0pt}\ \isavar{bnd}\ \isavar{P}\ \isavar{{\isasymGamma}}\ \isavar{c}{\isasymrbrakk}\ {\isasymLongrightarrow}\ \isaconst{gi{\isachardot}{\kern0pt}derives}\ \isavar{P}\ \isavar{{\isasymGamma}}\ \isavar{c}}%
}%
\SNIP{SIGA-Paper-Statements:thm:sgv-e0-step-rev+1-0}{%
\isakeywordONE{thm}\isamarkupfalse%
\ sgv{\isacharunderscore}{\kern0pt}e{\isadigit{0}}{\isacharunderscore}{\kern0pt}step{\isacharunderscore}{\kern0pt}rev%
\isanewline%
}%
\SNIP{SIGA-Paper-Statements:thm:sgv-e0-step-rev+1-1}{%
\isa{{\isasymlbrakk}\isaconst{sgf{\isacharunderscore}{\kern0pt}host}\ \isavar{slt}\ \isavar{sR}\ \isavar{E}\ \isavar{ar}\ \isavar{lv}\ \isavar{ante}{\isacharsemicolon}{\kern0pt}\ \isaconst{gi{\isachardot}{\kern0pt}derives}\ \isavar{P}\ \isavar{{\isasymGamma}}\ \isavar{c}{\isasymrbrakk}\ {\isasymLongrightarrow}\ \isaconst{sri{\isacharunderscore}{\kern0pt}host{\isachardot}{\kern0pt}sri{\isacharunderscore}{\kern0pt}derives}\ \isavar{E}\ \isavar{ar}\ \isavar{ante}\ {\isacharparenleft}{\kern0pt}\isaconst{sri{\isacharunderscore}{\kern0pt}tab{\isachardot}{\kern0pt}sgf{\isacharunderscore}{\kern0pt}gfix}\ \isavar{E}\ \isavar{ar}{\isacharparenright}{\kern0pt}\ \isavar{bnd}\ \isavar{P}\ \isavar{{\isasymGamma}}\ \isavar{c}}%
}%
\SNIP{SIGA-Paper-Statements:thm:sgf-ir-gfix+1-0}{%
\isakeywordONE{thm}\isamarkupfalse%
\ sgf{\isacharunderscore}{\kern0pt}ir{\isacharunderscore}{\kern0pt}gfix%
\isanewline%
}%
\SNIP{SIGA-Paper-Statements:thm:sgf-ir-gfix+1-1}{%
\isa{{\isasymlbrakk}\isaconst{sgf{\isacharunderscore}{\kern0pt}host}\ \isavar{slt}\ \isavar{sR}\ \isavar{E}\ \isavar{ar}\ \isavar{lv}\ \isavar{ante}{\isacharsemicolon}{\kern0pt}\ \isaconst{sri{\isacharunderscore}{\kern0pt}tab{\isachardot}{\kern0pt}sgf{\isacharunderscore}{\kern0pt}pos}\ \isavar{E}\ \isavar{ar}\ {\isadigit{1}}\ \isavar{{\isasymPhi}}{\isacharsemicolon}{\kern0pt}\ \isaconst{prf{\isacharunderscore}{\kern0pt}derives{\isachardot}{\kern0pt}entails}\ {\isacharparenleft}{\kern0pt}\isaconst{sri{\isacharunderscore}{\kern0pt}host{\isachardot}{\kern0pt}sri{\isacharunderscore}{\kern0pt}derives}\ \isavar{E}\ \isavar{ar}\ \isavar{ante}\ {\isacharparenleft}{\kern0pt}\isaconst{sri{\isacharunderscore}{\kern0pt}tab{\isachardot}{\kern0pt}sgf{\isacharunderscore}{\kern0pt}gfix}\ \isavar{E}\ \isavar{ar}{\isacharparenright}{\kern0pt}\ \isavar{bnd}{\isacharparenright}{\kern0pt}\ \isavar{{\isasymGamma}}\ {\isacharparenleft}{\kern0pt}\isaconst{sgf{\isacharunderscore}{\kern0pt}Gfix}\ \isavar{{\isasymPhi}}\ \isactrlbold {\isasymcdot}\ \isavar{x}{\isacharparenright}{\kern0pt}{\isacharsemicolon}{\kern0pt}\ \isaconst{prf{\isacharunderscore}{\kern0pt}derives{\isachardot}{\kern0pt}entails}\ {\isacharparenleft}{\kern0pt}\isaconst{sri{\isacharunderscore}{\kern0pt}host{\isachardot}{\kern0pt}sri{\isacharunderscore}{\kern0pt}derives}\ \isavar{E}\ \isavar{ar}\ \isavar{ante}\ {\isacharparenleft}{\kern0pt}\isaconst{sri{\isacharunderscore}{\kern0pt}tab{\isachardot}{\kern0pt}sgf{\isacharunderscore}{\kern0pt}gfix}\ \isavar{E}\ \isavar{ar}{\isacharparenright}{\kern0pt}\ \isavar{bnd}{\isacharparenright}{\kern0pt}\ {\isacharparenleft}{\kern0pt}\isaconst{trmVar}\ \isavar{i}\ \isactrlbold N\ {\isasymtriangleright}\ \isaconst{bsub}\ {\isacharparenleft}{\kern0pt}\isaconst{trmVar}\ \isavar{i}{\isacharparenright}{\kern0pt}\ {\isacharparenleft}{\kern0pt}\isaconst{sgf{\isacharunderscore}{\kern0pt}asub}\ {\isacharparenleft}{\kern0pt}\isactrlbold {\isasymlambda}\isavar{c}{\isacharparenright}{\kern0pt}\ \isavar{{\isasymPhi}}{\isacharparenright}{\kern0pt}\ {\isasymtriangleright}\ \isavar{{\isasymGamma}}{\isacharparenright}{\kern0pt}\ {\isacharparenleft}{\kern0pt}\isaconst{bsub}\ {\isacharparenleft}{\kern0pt}\isaconst{trmVar}\ \isavar{i}{\isacharparenright}{\kern0pt}\ \isavar{c}{\isacharparenright}{\kern0pt}{\isacharsemicolon}{\kern0pt}\ \isaconst{prf{\isacharunderscore}{\kern0pt}derives{\isachardot}{\kern0pt}entails}\ {\isacharparenleft}{\kern0pt}\isaconst{sri{\isacharunderscore}{\kern0pt}host{\isachardot}{\kern0pt}sri{\isacharunderscore}{\kern0pt}derives}\ \isavar{E}\ \isavar{ar}\ \isavar{ante}\ {\isacharparenleft}{\kern0pt}\isaconst{sri{\isacharunderscore}{\kern0pt}tab{\isachardot}{\kern0pt}sgf{\isacharunderscore}{\kern0pt}gfix}\ \isavar{E}\ \isavar{ar}{\isacharparenright}{\kern0pt}\ \isavar{bnd}{\isacharparenright}{\kern0pt}\ \isavar{{\isasymGamma}}\ {\isacharparenleft}{\kern0pt}\isavar{x}\ \isactrlbold N{\isacharparenright}{\kern0pt}{\isacharsemicolon}{\kern0pt}\ \isaconst{wftx}\ \isavar{E}\ \isavar{{\isasymPhi}}{\isacharsemicolon}{\kern0pt}\ \isaconst{wftx}\ \isavar{E}\ \isavar{c}{\isacharsemicolon}{\kern0pt}\ {\isasymnot}\ \isaconst{free}\ \isavar{i}\ \isavar{{\isasymGamma}}{\isacharsemicolon}{\kern0pt}\ {\isasymnot}\ \isaconst{free}\ \isavar{i}\ {\isacharparenleft}{\kern0pt}\isactrlbold {\isasymlambda}\isavar{c}{\isacharparenright}{\kern0pt}{\isacharsemicolon}{\kern0pt}\ {\isasymnot}\ \isaconst{free}\ \isavar{i}\ {\isacharparenleft}{\kern0pt}\isactrlbold {\isasymlambda}{\isacharparenleft}{\kern0pt}\isactrlbold {\isasymlambda}\isavar{{\isasymPhi}}{\isacharparenright}{\kern0pt}{\isacharparenright}{\kern0pt}{\isasymrbrakk}\ {\isasymLongrightarrow}\ \isaconst{prf{\isacharunderscore}{\kern0pt}derives{\isachardot}{\kern0pt}entails}\ {\isacharparenleft}{\kern0pt}\isaconst{sri{\isacharunderscore}{\kern0pt}host{\isachardot}{\kern0pt}sri{\isacharunderscore}{\kern0pt}derives}\ \isavar{E}\ \isavar{ar}\ \isavar{ante}\ {\isacharparenleft}{\kern0pt}\isaconst{sri{\isacharunderscore}{\kern0pt}tab{\isachardot}{\kern0pt}sgf{\isacharunderscore}{\kern0pt}gfix}\ \isavar{E}\ \isavar{ar}{\isacharparenright}{\kern0pt}\ \isavar{bnd}{\isacharparenright}{\kern0pt}\ \isavar{{\isasymGamma}}\ {\isacharparenleft}{\kern0pt}\isaconst{bsub}\ \isavar{x}\ \isavar{c}{\isacharparenright}{\kern0pt}}%
}%
\SNIP{SIGA-Paper-Statements:thm:cvg-cnvG-finS+1-0}{%
\isakeywordONE{thm}\isamarkupfalse%
\ cvg{\isacharunderscore}{\kern0pt}cnvG{\isacharunderscore}{\kern0pt}finS%
\isanewline%
}%
\SNIP{SIGA-Paper-Statements:thm:cvg-cnvG-finS+1-1}{%
\isa{{\isasymlbrakk}\isaconst{sgf{\isacharunderscore}{\kern0pt}host}\ \isavar{slt}\ \isavar{sR}\ \isavar{E}\ \isavar{ar}\ \isavar{lv}\ \isavar{ante}{\isacharsemicolon}{\kern0pt}\ \isaconst{c{\isadigit{3}}x{\isacharunderscore}{\kern0pt}trcCG}\ \isavar{slt}\ \isavar{sR}\ \isavar{E}\ \isavar{ar}\ \isavar{lv}\ \isavar{ante}\ \isavar{bnd}\ \isavar{PhiL}\ \isavar{spsL}{\isacharsemicolon}{\kern0pt}\ \isaconst{c{\isadigit{3}}x{\isacharunderscore}{\kern0pt}trcC}\ \isavar{slt}\ \isavar{sR}\ \isavar{E}\ \isavar{ar}\ \isavar{lv}\ \isavar{ante}\ \isavar{PhiH}\ \isavar{spsH}{\isacharsemicolon}{\kern0pt}\ \isaconst{set}\ \isavar{spsL}\ {\isasymsubseteq}\ \isaconst{set}\ \isavar{spsH}{\isacharsemicolon}{\kern0pt}\ \isaconst{distinct}\ {\isacharparenleft}{\kern0pt}\isaconst{map}\ \isaconst{sp{\isacharunderscore}{\kern0pt}k}\ \isavar{spsH}{\isacharparenright}{\kern0pt}{\isacharsemicolon}{\kern0pt}\ \isaconst{set}\ \isavar{ks}\ {\isasymsubseteq}\ \isaconst{sp{\isacharunderscore}{\kern0pt}k}\ {\isacharbackquote}{\kern0pt}\ \isaconst{set}\ \isavar{spsL}{\isasymrbrakk}\ {\isasymLongrightarrow}\ \isaconst{c{\isadigit{3}}x{\isacharunderscore}{\kern0pt}cnvG}\ \isavar{slt}\ \isavar{sR}\ \isavar{E}\ \isavar{ar}\ \isavar{lv}\ \isavar{ante}\ \isavar{bnd}\ \isavar{PhiL}\ \isavar{spsL}\ \isavar{PhiH}\ \isavar{spsH}\ {\isacharparenleft}{\kern0pt}{\isacharparenleft}{\kern0pt}\isactrlbold {\isasymcdot}{\isacharparenright}{\kern0pt}\ {\isacharparenleft}{\kern0pt}\isaconst{cmp}\ {\isacharparenleft}{\kern0pt}\isaconst{wftXdIdx}\ {\isacharparenleft}{\kern0pt}\isaconst{miG}\ {\isacharparenleft}{\kern0pt}\isaconst{finMemIdx}\ \isavar{ks}{\isacharparenright}{\kern0pt}{\isacharparenright}{\kern0pt}{\isacharparenright}{\kern0pt}\ \isactrlbold {\isasymcdot}\ \isactrlbold {\isadigit{0}}{\isacharparenright}{\kern0pt}{\isacharparenright}{\kern0pt}\ {\isacharparenleft}{\kern0pt}{\isasymlambda}{\isacharunderscore}{\kern0pt}{\isachardot}{\kern0pt}\ \isactrlbold {\isadigit{0}}\ \isactrlbold {\isacharequal}{\kern0pt}\ \isactrlbold S\ \isactrlbold {\isadigit{0}}{\isacharparenright}{\kern0pt}}%
}%
\SNIP{SIGA-Paper-Statements:thm:c3x-pair-sub+1-0}{%
\isakeywordONE{thm}\isamarkupfalse%
\ c{\isadigit{3}}x{\isacharunderscore}{\kern0pt}pair{\isacharunderscore}{\kern0pt}sub%
\isanewline%
}%
\SNIP{SIGA-Paper-Statements:thm:c3x-pair-sub+1-1}{%
\isa{{\isasymlbrakk}\isaconst{sgf{\isacharunderscore}{\kern0pt}host}\ \isavar{slt}\ \isavar{sR}\ \isavar{E}\ \isavar{ar}\ \isavar{lv}\ \isavar{ante}{\isacharsemicolon}{\kern0pt}\ \isaconst{c{\isadigit{3}}x{\isacharunderscore}{\kern0pt}trcCG}\ \isavar{slt}\ \isavar{sR}\ \isavar{E}\ \isavar{ar}\ \isavar{lv}\ \isavar{ante}\ \isavar{bnd}\ \isavar{PhiL}\ \isavar{spsL}{\isacharsemicolon}{\kern0pt}\ \isaconst{c{\isadigit{3}}x{\isacharunderscore}{\kern0pt}trcC}\ \isavar{slt}\ \isavar{sR}\ \isavar{E}\ \isavar{ar}\ \isavar{lv}\ \isavar{ante}\ \isavar{PhiH}\ \isavar{spsH}{\isacharsemicolon}{\kern0pt}\ \isaconst{set}\ \isavar{spsL}\ {\isasymsubseteq}\ \isaconst{set}\ \isavar{spsH}{\isasymrbrakk}\ {\isasymLongrightarrow}\ \isaconst{c{\isadigit{3}}x{\isacharunderscore}{\kern0pt}pair}\ \isavar{slt}\ \isavar{sR}\ \isavar{E}\ \isavar{ar}\ \isavar{lv}\ \isavar{ante}\ \isavar{bnd}\ \isavar{PhiL}\ \isavar{spsL}\ \isavar{PhiH}\ \isavar{spsH}}%
}%
\SNIP{SIGA-Paper-Statements:thm:sc-acc-num+1-0}{%
\isakeywordONE{thm}\isamarkupfalse%
\ sc{\isacharunderscore}{\kern0pt}acc{\isacharunderscore}{\kern0pt}num%
\isanewline%
}%
\SNIP{SIGA-Paper-Statements:thm:sc-acc-num+1-1}{%
\isa{{\isasymlbrakk}\isaconst{sgf{\isacharunderscore}{\kern0pt}host}\ \isavar{slt}\ \isavar{sR}\ \isavar{E}\ \isavar{ar}\ \isavar{lv}\ \isavar{ante}{\isacharsemicolon}{\kern0pt}\ \isaconst{wfcW}\ {\isacharparenleft}{\kern0pt}\isaconst{wftx}\ \isavar{E}{\isacharparenright}{\kern0pt}\ \isavar{{\isasymGamma}}{\isacharsemicolon}{\kern0pt}\ \isaconst{sri{\isacharunderscore}{\kern0pt}host{\isachardot}{\kern0pt}sgv{\isacharunderscore}{\kern0pt}entR}\ \isavar{E}\ \isavar{ar}\ \isavar{ante}\ {\isacharparenleft}{\kern0pt}\isaconst{sri{\isacharunderscore}{\kern0pt}tab{\isachardot}{\kern0pt}sgf{\isacharunderscore}{\kern0pt}gfix}\ \isavar{E}\ \isavar{ar}{\isacharparenright}{\kern0pt}\ \isavar{bnd}\ \isavar{{\isasymGamma}}\ {\isacharparenleft}{\kern0pt}\isavar{z}\ \isactrlbold N{\isacharparenright}{\kern0pt}{\isasymrbrakk}\ {\isasymLongrightarrow}\ \isaconst{prf{\isacharunderscore}{\kern0pt}derives{\isachardot}{\kern0pt}entails}\ {\isacharparenleft}{\kern0pt}\isaconst{sri{\isacharunderscore}{\kern0pt}host{\isachardot}{\kern0pt}sri{\isacharunderscore}{\kern0pt}derives}\ \isavar{E}\ \isavar{ar}\ \isavar{ante}\ {\isacharparenleft}{\kern0pt}\isaconst{sri{\isacharunderscore}{\kern0pt}tab{\isachardot}{\kern0pt}sgf{\isacharunderscore}{\kern0pt}gfix}\ \isavar{E}\ \isavar{ar}{\isacharparenright}{\kern0pt}\ \isavar{bnd}{\isacharparenright}{\kern0pt}\ \isavar{{\isasymGamma}}\ {\isacharparenleft}{\kern0pt}\isaconst{sri{\isacharunderscore}{\kern0pt}acc}\ \isaconst{sri{\isacharunderscore}{\kern0pt}ltR}\ \isactrlbold {\isasymcdot}\ \isavar{z}{\isacharparenright}{\kern0pt}}%
}%
\SNIP{SIGA-Paper-Statements:thm:sgcw-WF-T+1-0}{%
\isakeywordONE{thm}\isamarkupfalse%
\ sgcw{\isacharunderscore}{\kern0pt}WF{\isacharunderscore}{\kern0pt}T%
\isanewline%
}%
\SNIP{SIGA-Paper-Statements:thm:sgcw-WF-T+1-1}{%
\isa{{\isasymlbrakk}\isaconst{sgf{\isacharunderscore}{\kern0pt}host}\ \isavar{slt}\ \isavar{sR}\ \isavar{E}\ \isavar{ar}\ \isavar{lv}\ \isavar{ante}{\isacharsemicolon}{\kern0pt}\ \isaconst{prf{\isacharunderscore}{\kern0pt}derives{\isachardot}{\kern0pt}entails}\ {\isacharparenleft}{\kern0pt}\isaconst{sri{\isacharunderscore}{\kern0pt}host{\isachardot}{\kern0pt}sri{\isacharunderscore}{\kern0pt}derives}\ \isavar{E}\ \isavar{ar}\ \isavar{ante}\ {\isacharparenleft}{\kern0pt}\isaconst{sri{\isacharunderscore}{\kern0pt}tab{\isachardot}{\kern0pt}sgf{\isacharunderscore}{\kern0pt}gfix}\ \isavar{E}\ \isavar{ar}{\isacharparenright}{\kern0pt}\ \isavar{bnd}{\isacharparenright}{\kern0pt}\ {\isasymemptyset}\ {\isacharparenleft}{\kern0pt}\isactrlbold A\ \isactrlbold {\isasymcdot}\ {\isacharparenleft}{\kern0pt}\isactrlbold {\isasymlambda}\isaconst{sri{\isacharunderscore}{\kern0pt}acc}\ {\isacharparenleft}{\kern0pt}\isaconst{pkR}\ {\isacharparenleft}{\kern0pt}\isaconst{pjLtIdx}\ \isaconst{otqVIdx}\ \isaconst{otq{\isadigit{3}}Idx}{\isacharparenright}{\kern0pt}{\isacharparenright}{\kern0pt}\ \isactrlbold {\isasymcdot}\ \isactrlbold v\isactrlsub {\isadigit{0}}{\isacharparenright}{\kern0pt}{\isacharparenright}{\kern0pt}{\isasymrbrakk}\ {\isasymLongrightarrow}\ \isaconst{prf{\isacharunderscore}{\kern0pt}derives{\isachardot}{\kern0pt}entails}\ {\isacharparenleft}{\kern0pt}\isaconst{sri{\isacharunderscore}{\kern0pt}host{\isachardot}{\kern0pt}sri{\isacharunderscore}{\kern0pt}derives}\ \isavar{E}\ \isavar{ar}\ \isavar{ante}\ {\isacharparenleft}{\kern0pt}\isaconst{sri{\isacharunderscore}{\kern0pt}tab{\isachardot}{\kern0pt}sgf{\isacharunderscore}{\kern0pt}gfix}\ \isavar{E}\ \isavar{ar}{\isacharparenright}{\kern0pt}\ \isavar{bnd}{\isacharparenright}{\kern0pt}\ {\isasymemptyset}\ {\isacharparenleft}{\kern0pt}\isaconst{trmWF}\ \isaconst{trmNatD}\ {\isacharparenleft}{\kern0pt}\isaconst{pkR}\ {\isacharparenleft}{\kern0pt}\isaconst{pjLtIdx}\ \isaconst{otqVIdx}\ \isaconst{otq{\isadigit{3}}Idx}{\isacharparenright}{\kern0pt}{\isacharparenright}{\kern0pt}{\isacharparenright}{\kern0pt}}%
}%
\SNIP{SIGA-Paper-Statements:thm:sgc-via+1-0}{%
\isakeywordONE{thm}\isamarkupfalse%
\ sgc{\isacharunderscore}{\kern0pt}via%
\isanewline%
}%
\SNIP{SIGA-Paper-Statements:thm:sgc-via+1-1}{%
\isa{{\isasymlbrakk}\isaconst{sgf{\isacharunderscore}{\kern0pt}host}\ \isavar{slt}\ \isavar{sR}\ \isavar{E}\ \isavar{ar}\ \isavar{lv}\ \isavar{ante}{\isacharsemicolon}{\kern0pt}\ {\isasymAnd}\isabound{{\isasymDelta}}{\isachardot}{\kern0pt}\ {\isasymlbrakk}\isaconst{wfc}\ \isabound{{\isasymDelta}}{\isacharsemicolon}{\kern0pt}\ {\isasymAnd}\isabound{a}{\isachardot}{\kern0pt}\ \isabound{a}\ {\isasymin}\ \isaconst{set}\ \isavar{as}\ {\isasymLongrightarrow}\ \isaconst{entails}\ \isabound{{\isasymDelta}}\ \isabound{a}{\isasymrbrakk}\ {\isasymLongrightarrow}\ \isaconst{entails}\ \isabound{{\isasymDelta}}\ \isavar{c}{\isacharsemicolon}{\kern0pt}\ {\isasymAnd}\isabound{a}{\isachardot}{\kern0pt}\ \isabound{a}\ {\isasymin}\ \isaconst{set}\ \isavar{as}\ {\isasymLongrightarrow}\ \isaconst{sri{\isacharunderscore}{\kern0pt}host{\isachardot}{\kern0pt}sgv{\isacharunderscore}{\kern0pt}entR}\ \isavar{E}\ \isavar{ar}\ \isavar{ante}\ {\isacharparenleft}{\kern0pt}\isaconst{sri{\isacharunderscore}{\kern0pt}tab{\isachardot}{\kern0pt}sgf{\isacharunderscore}{\kern0pt}gfix}\ \isavar{E}\ \isavar{ar}{\isacharparenright}{\kern0pt}\ \isavar{bnd}\ \isavar{{\isasymGamma}}\ \isabound{a}{\isasymrbrakk}\ {\isasymLongrightarrow}\ \isaconst{sri{\isacharunderscore}{\kern0pt}host{\isachardot}{\kern0pt}sgv{\isacharunderscore}{\kern0pt}entR}\ \isavar{E}\ \isavar{ar}\ \isavar{ante}\ {\isacharparenleft}{\kern0pt}\isaconst{sri{\isacharunderscore}{\kern0pt}tab{\isachardot}{\kern0pt}sgf{\isacharunderscore}{\kern0pt}gfix}\ \isavar{E}\ \isavar{ar}{\isacharparenright}{\kern0pt}\ \isavar{bnd}\ \isavar{{\isasymGamma}}\ \isavar{c}}%
}%
\SNIP{SIGA-Paper-Statements:thm:sgc-GTI-of-WF-R+1-0}{%
\isakeywordONE{thm}\isamarkupfalse%
\ sgc{\isacharunderscore}{\kern0pt}GTI{\isacharunderscore}{\kern0pt}of{\isacharunderscore}{\kern0pt}WF{\isacharunderscore}{\kern0pt}R%
\isanewline%
}%
\SNIP{SIGA-Paper-Statements:thm:sgc-GTI-of-WF-R+1-1}{%
\isa{{\isasymlbrakk}\isaconst{sgf{\isacharunderscore}{\kern0pt}host}\ \isavar{slt}\ \isavar{sR}\ \isavar{E}\ \isavar{ar}\ \isavar{lv}\ \isavar{ante}{\isacharsemicolon}{\kern0pt}\ \isaconst{Syntax{\isacharunderscore}{\kern0pt}Term{\isachardot}{\kern0pt}closed}\ \isavar{F}{\isacharsemicolon}{\kern0pt}\ \isaconst{Syntax{\isacharunderscore}{\kern0pt}Term{\isachardot}{\kern0pt}closed}\ \isavar{od}{\isacharsemicolon}{\kern0pt}\ \isaconst{Syntax{\isacharunderscore}{\kern0pt}Term{\isachardot}{\kern0pt}closed}\ \isavar{lt}{\isacharsemicolon}{\kern0pt}\ \isaconst{Syntax{\isacharunderscore}{\kern0pt}Term{\isachardot}{\kern0pt}closed}\ \isavar{R}{\isacharsemicolon}{\kern0pt}\ \isaconst{wft}\ \isavar{F}{\isacharsemicolon}{\kern0pt}\ \isaconst{wft}\ \isavar{od}{\isacharsemicolon}{\kern0pt}\ \isaconst{wft}\ \isavar{lt}{\isacharsemicolon}{\kern0pt}\ \isaconst{wft}\ \isavar{R}{\isacharsemicolon}{\kern0pt}\ \isaconst{entails}\ {\isasymemptyset}\ {\isacharparenleft}{\kern0pt}\isaconst{gzItTF}\ \isavar{F}{\isacharparenright}{\kern0pt}{\isacharsemicolon}{\kern0pt}\ \isaconst{entails}\ {\isasymemptyset}\ {\isacharparenleft}{\kern0pt}\isactrlbold A\ \isactrlbold {\isasymcdot}\ {\isacharparenleft}{\kern0pt}\isactrlbold {\isasymlambda}{\isacharparenleft}{\kern0pt}\isavar{od}\ \isactrlbold {\isasymcdot}\ \isactrlbold v\isactrlsub {\isadigit{0}}\ \isactrlbold N{\isacharparenright}{\kern0pt}{\isacharparenright}{\kern0pt}{\isacharparenright}{\kern0pt}{\isacharsemicolon}{\kern0pt}\ \isaconst{entails}\ {\isasymemptyset}\ {\isacharparenleft}{\kern0pt}\isaconst{gzCmpR}\ \isavar{R}\ \isavar{lt}{\isacharparenright}{\kern0pt}{\isacharsemicolon}{\kern0pt}\ \isaconst{wfcW}\ {\isacharparenleft}{\kern0pt}\isaconst{wftx}\ \isavar{E}{\isacharparenright}{\kern0pt}\ \isavar{{\isasymGamma}}{\isacharsemicolon}{\kern0pt}\ \isaconst{sri{\isacharunderscore}{\kern0pt}host{\isachardot}{\kern0pt}sgv{\isacharunderscore}{\kern0pt}entR}\ \isavar{E}\ \isavar{ar}\ \isavar{ante}\ {\isacharparenleft}{\kern0pt}\isaconst{sri{\isacharunderscore}{\kern0pt}tab{\isachardot}{\kern0pt}sgf{\isacharunderscore}{\kern0pt}gfix}\ \isavar{E}\ \isavar{ar}{\isacharparenright}{\kern0pt}\ \isavar{bnd}\ \isavar{{\isasymGamma}}\ {\isacharparenleft}{\kern0pt}\isaconst{trmWF}\ \isaconst{trmNatD}\ \isavar{R}{\isacharparenright}{\kern0pt}{\isasymrbrakk}\ {\isasymLongrightarrow}\ \isaconst{sri{\isacharunderscore}{\kern0pt}host{\isachardot}{\kern0pt}sgv{\isacharunderscore}{\kern0pt}entR}\ \isavar{E}\ \isavar{ar}\ \isavar{ante}\ {\isacharparenleft}{\kern0pt}\isaconst{sri{\isacharunderscore}{\kern0pt}tab{\isachardot}{\kern0pt}sgf{\isacharunderscore}{\kern0pt}gfix}\ \isavar{E}\ \isavar{ar}{\isacharparenright}{\kern0pt}\ \isavar{bnd}\ \isavar{{\isasymGamma}}\ {\isacharparenleft}{\kern0pt}\isaconst{gzTIF}\ \isavar{F}\ \isavar{od}\ \isavar{lt}{\isacharparenright}{\kern0pt}}%
}%
\SNIP{SIGA-Paper-Statements:thm:sgc-B87-lit-T+1-0}{%
\isakeywordONE{thm}\isamarkupfalse%
\ sgc{\isacharunderscore}{\kern0pt}B{\isadigit{8}}{\isadigit{7}}{\isacharunderscore}{\kern0pt}lit{\isacharunderscore}{\kern0pt}T%
\isanewline%
}%
\SNIP{SIGA-Paper-Statements:thm:sgc-B87-lit-T+1-1}{%
\isa{{\isasymlbrakk}\isaconst{sgf{\isacharunderscore}{\kern0pt}host}\ \isavar{slt}\ \isavar{sR}\ \isavar{E}\ \isavar{ar}\ \isavar{lv}\ \isavar{ante}{\isacharsemicolon}{\kern0pt}\ \isaconst{prf{\isacharunderscore}{\kern0pt}derives{\isachardot}{\kern0pt}entails}\ {\isacharparenleft}{\kern0pt}\isaconst{sri{\isacharunderscore}{\kern0pt}host{\isachardot}{\kern0pt}sri{\isacharunderscore}{\kern0pt}derives}\ \isavar{E}\ \isavar{ar}\ \isavar{ante}\ {\isacharparenleft}{\kern0pt}\isaconst{sri{\isacharunderscore}{\kern0pt}tab{\isachardot}{\kern0pt}sgf{\isacharunderscore}{\kern0pt}gfix}\ \isavar{E}\ \isavar{ar}{\isacharparenright}{\kern0pt}\ \isavar{bnd}{\isacharparenright}{\kern0pt}\ {\isasymemptyset}\ {\isacharparenleft}{\kern0pt}\isaconst{trmWF}\ \isaconst{trmNatD}\ {\isacharparenleft}{\kern0pt}\isaconst{oOpCK}\ \isavar{k}{\isacharparenright}{\kern0pt}{\isacharparenright}{\kern0pt}{\isasymrbrakk}\ {\isasymLongrightarrow}\ \isaconst{prf{\isacharunderscore}{\kern0pt}derives{\isachardot}{\kern0pt}entails}\ {\isacharparenleft}{\kern0pt}\isaconst{sri{\isacharunderscore}{\kern0pt}host{\isachardot}{\kern0pt}sri{\isacharunderscore}{\kern0pt}derives}\ \isavar{E}\ \isavar{ar}\ \isavar{ante}\ {\isacharparenleft}{\kern0pt}\isaconst{sri{\isacharunderscore}{\kern0pt}tab{\isachardot}{\kern0pt}sgf{\isacharunderscore}{\kern0pt}gfix}\ \isavar{E}\ \isavar{ar}{\isacharparenright}{\kern0pt}\ \isavar{bnd}{\isacharparenright}{\kern0pt}\ {\isasymemptyset}\ {\isacharparenleft}{\kern0pt}\isaconst{sgcLit}\ \isavar{k}{\isacharparenright}{\kern0pt}}%
}%
\SNIP{SIGA-Paper-Statements:thm:sgc-B87-uni-T+1-0}{%
\isakeywordONE{thm}\isamarkupfalse%
\ sgc{\isacharunderscore}{\kern0pt}B{\isadigit{8}}{\isadigit{7}}{\isacharunderscore}{\kern0pt}uni{\isacharunderscore}{\kern0pt}T%
\isanewline%
}%
\SNIP{SIGA-Paper-Statements:thm:sgc-B87-uni-T+1-1}{%
\isa{{\isasymlbrakk}\isaconst{sgf{\isacharunderscore}{\kern0pt}host}\ \isavar{slt}\ \isavar{sR}\ \isavar{E}\ \isavar{ar}\ \isavar{lv}\ \isavar{ante}{\isacharsemicolon}{\kern0pt}\ \isaconst{prf{\isacharunderscore}{\kern0pt}derives{\isachardot}{\kern0pt}entails}\ {\isacharparenleft}{\kern0pt}\isaconst{sri{\isacharunderscore}{\kern0pt}host{\isachardot}{\kern0pt}sri{\isacharunderscore}{\kern0pt}derives}\ \isavar{E}\ \isavar{ar}\ \isavar{ante}\ {\isacharparenleft}{\kern0pt}\isaconst{sri{\isacharunderscore}{\kern0pt}tab{\isachardot}{\kern0pt}sgf{\isacharunderscore}{\kern0pt}gfix}\ \isavar{E}\ \isavar{ar}{\isacharparenright}{\kern0pt}\ \isavar{bnd}{\isacharparenright}{\kern0pt}\ {\isasymemptyset}\ {\isacharparenleft}{\kern0pt}\isaconst{trmWF}\ \isaconst{trmNatD}\ \isaconst{oOpC}{\isacharparenright}{\kern0pt}{\isasymrbrakk}\ {\isasymLongrightarrow}\ \isaconst{prf{\isacharunderscore}{\kern0pt}derives{\isachardot}{\kern0pt}entails}\ {\isacharparenleft}{\kern0pt}\isaconst{sri{\isacharunderscore}{\kern0pt}host{\isachardot}{\kern0pt}sri{\isacharunderscore}{\kern0pt}derives}\ \isavar{E}\ \isavar{ar}\ \isavar{ante}\ {\isacharparenleft}{\kern0pt}\isaconst{sri{\isacharunderscore}{\kern0pt}tab{\isachardot}{\kern0pt}sgf{\isacharunderscore}{\kern0pt}gfix}\ \isavar{E}\ \isavar{ar}{\isacharparenright}{\kern0pt}\ \isavar{bnd}{\isacharparenright}{\kern0pt}\ {\isasymemptyset}\ \isaconst{sgcUni}}%
}%
\SNIP{SIGA-Paper-Statements:context:sgf-hostG+5-0}{%
\isakeywordONE{context}\isamarkupfalse%
\ sgf{\isacharunderscore}{\kern0pt}hostG%
}%
\SNIP{SIGA-Paper-Statements:thm:sgv-iga-incl+1-0}{%
\isakeywordONE{thm}\isamarkupfalse%
\ sgv{\isacharunderscore}{\kern0pt}iga{\isacharunderscore}{\kern0pt}incl%
\isanewline%
}%
\SNIP{SIGA-Paper-Statements:thm:sgv-iga-incl+1-1}{%
\isa{{\isasymlbrakk}\isaconst{sgf{\isacharunderscore}{\kern0pt}hostG}\ \isavar{slt}\ \isavar{sR}\ \isavar{E}\ \isavar{ar}\ \isavar{lv}\ \isavar{ante}\ \isavar{X}\ \isavar{bnd}{\isacharsemicolon}{\kern0pt}\ \isaconst{prf{\isacharunderscore}{\kern0pt}derives{\isachardot}{\kern0pt}entails}\ \isaconst{gi{\isachardot}{\kern0pt}derives}\ \isavar{{\isasymGamma}}\ \isavar{c}{\isasymrbrakk}\ {\isasymLongrightarrow}\ \isaconst{prf{\isacharunderscore}{\kern0pt}derives{\isachardot}{\kern0pt}entails}\ {\isacharparenleft}{\kern0pt}\isaconst{sri{\isacharunderscore}{\kern0pt}host{\isachardot}{\kern0pt}sri{\isacharunderscore}{\kern0pt}derives}\ \isavar{E}\ \isavar{ar}\ \isavar{ante}\ \isavar{X}\ \isavar{bnd}{\isacharparenright}{\kern0pt}\ \isavar{{\isasymGamma}}\ \isavar{c}}%
}%
\SNIP{SIGA-Paper-Statements:thm:sgv-gcalc-gfix+1-0}{%
\isakeywordONE{thm}\isamarkupfalse%
\ sgv{\isacharunderscore}{\kern0pt}gcalc{\isacharunderscore}{\kern0pt}gfix%
\isanewline%
}%
\SNIP{SIGA-Paper-Statements:thm:sgv-gcalc-gfix+1-1}{%
\isa{\isaconst{sgf{\isacharunderscore}{\kern0pt}hostG}\ \isavar{slt}\ \isavar{sR}\ \isavar{E}\ \isavar{ar}\ \isavar{lv}\ \isavar{ante}\ \isavar{X}\ \isavar{bnd}\ {\isasymLongrightarrow}\ \isaconst{gcalc{\isacharunderscore}{\kern0pt}gfix}\ {\isacharparenleft}{\kern0pt}\isaconst{sri{\isacharunderscore}{\kern0pt}host{\isachardot}{\kern0pt}sgv{\isacharunderscore}{\kern0pt}entR}\ \isavar{E}\ \isavar{ar}\ \isavar{ante}\ \isavar{X}\ \isavar{bnd}{\isacharparenright}{\kern0pt}}%
}%
\SNIP{SIGA-Paper-Statements:thm:sgv-ir-gfix-par+1-0}{%
\isakeywordONE{thm}\isamarkupfalse%
\ sgv{\isacharunderscore}{\kern0pt}ir{\isacharunderscore}{\kern0pt}gfix{\isacharunderscore}{\kern0pt}par%
\isanewline%
}%
\SNIP{SIGA-Paper-Statements:thm:sgv-ir-gfix-par+1-1}{%
\isa{{\isasymlbrakk}\isaconst{sgf{\isacharunderscore}{\kern0pt}hostG}\ \isavar{slt}\ \isavar{sR}\ \isavar{E}\ \isavar{ar}\ \isavar{lv}\ \isavar{ante}\ \isavar{X}\ \isavar{bnd}{\isacharsemicolon}{\kern0pt}\ \isaconst{posP}\ {\isadigit{1}}\ \isavar{{\isasymPhi}}{\isacharsemicolon}{\kern0pt}\ \isaconst{sri{\isacharunderscore}{\kern0pt}host{\isachardot}{\kern0pt}sgv{\isacharunderscore}{\kern0pt}entR}\ \isavar{E}\ \isavar{ar}\ \isavar{ante}\ \isavar{X}\ \isavar{bnd}\ \isavar{{\isasymGamma}}\ {\isacharparenleft}{\kern0pt}\isaconst{trmGfix}\ \isavar{{\isasymPhi}}\ \isactrlbold {\isasymcdot}\ \isavar{x}{\isacharparenright}{\kern0pt}{\isacharsemicolon}{\kern0pt}\ \isaconst{sri{\isacharunderscore}{\kern0pt}host{\isachardot}{\kern0pt}sgv{\isacharunderscore}{\kern0pt}entR}\ \isavar{E}\ \isavar{ar}\ \isavar{ante}\ \isavar{X}\ \isavar{bnd}\ {\isacharparenleft}{\kern0pt}\isaconst{trmVar}\ \isavar{i}\ \isactrlbold N\ {\isasymtriangleright}\ \isaconst{bsub}\ {\isacharparenleft}{\kern0pt}\isaconst{trmVar}\ \isavar{i}{\isacharparenright}{\kern0pt}\ {\isacharparenleft}{\kern0pt}\isaconst{asub}\ {\isacharparenleft}{\kern0pt}\isactrlbold {\isasymlambda}\isavar{c}{\isacharparenright}{\kern0pt}\ \isavar{{\isasymPhi}}{\isacharparenright}{\kern0pt}\ {\isasymtriangleright}\ \isavar{{\isasymGamma}}{\isacharparenright}{\kern0pt}\ {\isacharparenleft}{\kern0pt}\isaconst{bsub}\ {\isacharparenleft}{\kern0pt}\isaconst{trmVar}\ \isavar{i}{\isacharparenright}{\kern0pt}\ \isavar{c}{\isacharparenright}{\kern0pt}{\isacharsemicolon}{\kern0pt}\ \isaconst{sri{\isacharunderscore}{\kern0pt}host{\isachardot}{\kern0pt}sgv{\isacharunderscore}{\kern0pt}entR}\ \isavar{E}\ \isavar{ar}\ \isavar{ante}\ \isavar{X}\ \isavar{bnd}\ \isavar{{\isasymGamma}}\ {\isacharparenleft}{\kern0pt}\isavar{x}\ \isactrlbold N{\isacharparenright}{\kern0pt}{\isacharsemicolon}{\kern0pt}\ \isaconst{wft}\ \isavar{{\isasymPhi}}{\isacharsemicolon}{\kern0pt}\ \isaconst{wft}\ \isavar{c}{\isacharsemicolon}{\kern0pt}\ {\isasymnot}\ \isaconst{free}\ \isavar{i}\ \isavar{{\isasymGamma}}{\isacharsemicolon}{\kern0pt}\ {\isasymnot}\ \isaconst{free}\ \isavar{i}\ {\isacharparenleft}{\kern0pt}\isactrlbold {\isasymlambda}\isavar{c}{\isacharparenright}{\kern0pt}{\isacharsemicolon}{\kern0pt}\ {\isasymnot}\ \isaconst{free}\ \isavar{i}\ {\isacharparenleft}{\kern0pt}\isactrlbold {\isasymlambda}{\isacharparenleft}{\kern0pt}\isactrlbold {\isasymlambda}\isavar{{\isasymPhi}}{\isacharparenright}{\kern0pt}{\isacharparenright}{\kern0pt}{\isasymrbrakk}\ {\isasymLongrightarrow}\ \isaconst{sri{\isacharunderscore}{\kern0pt}host{\isachardot}{\kern0pt}sgv{\isacharunderscore}{\kern0pt}entR}\ \isavar{E}\ \isavar{ar}\ \isavar{ante}\ \isavar{X}\ \isavar{bnd}\ \isavar{{\isasymGamma}}\ {\isacharparenleft}{\kern0pt}\isaconst{bsub}\ \isavar{x}\ \isavar{c}{\isacharparenright}{\kern0pt}}%
}%
\SNIP{SIGA-Paper-Statements:thm:sgv-acc-intro+1-0}{%
\isakeywordONE{thm}\isamarkupfalse%
\ sgv{\isacharunderscore}{\kern0pt}acc{\isacharunderscore}{\kern0pt}intro%
\isanewline%
}%
\SNIP{SIGA-Paper-Statements:thm:sgv-acc-intro+1-1}{%
\isa{{\isasymlbrakk}\isaconst{sgf{\isacharunderscore}{\kern0pt}hostG}\ \isavar{slt}\ \isavar{sR}\ \isavar{E}\ \isavar{ar}\ \isavar{lv}\ \isavar{ante}\ \isavar{X}\ \isavar{bnd}{\isacharsemicolon}{\kern0pt}\ \isaconst{wfcW}\ {\isacharparenleft}{\kern0pt}\isaconst{wftx}\ \isavar{E}{\isacharparenright}{\kern0pt}\ \isavar{{\isasymGamma}}{\isacharsemicolon}{\kern0pt}\ \isaconst{Syntax{\isacharunderscore}{\kern0pt}Term{\isachardot}{\kern0pt}closed}\ \isavar{R}{\isacharsemicolon}{\kern0pt}\ \isaconst{wft}\ \isavar{R}{\isacharsemicolon}{\kern0pt}\ \isaconst{wft}\ \isavar{x}{\isacharsemicolon}{\kern0pt}\ {\isasymAnd}\isabound{{\isasymDelta}}\ \isabound{j}{\isachardot}{\kern0pt}\ {\isasymlbrakk}\isaconst{wfcW}\ {\isacharparenleft}{\kern0pt}\isaconst{wftx}\ \isavar{E}{\isacharparenright}{\kern0pt}\ \isabound{{\isasymDelta}}{\isacharsemicolon}{\kern0pt}\ \isaconst{sgf{\isacharunderscore}{\kern0pt}hostG{\isachardot}{\kern0pt}sgv{\isacharunderscore}{\kern0pt}ext}\ \isavar{E}\ \isavar{ar}\ \isavar{ante}\ \isavar{X}\ \isavar{bnd}\ \isavar{{\isasymGamma}}\ \isabound{{\isasymDelta}}{\isacharsemicolon}{\kern0pt}\ \isaconst{sri{\isacharunderscore}{\kern0pt}host{\isachardot}{\kern0pt}sgv{\isacharunderscore}{\kern0pt}entR}\ \isavar{E}\ \isavar{ar}\ \isavar{ante}\ \isavar{X}\ \isavar{bnd}\ \isabound{{\isasymDelta}}\ {\isacharparenleft}{\kern0pt}\isabound{j}\ \isactrlbold N{\isacharparenright}{\kern0pt}{\isasymrbrakk}\ {\isasymLongrightarrow}\ \isaconst{sri{\isacharunderscore}{\kern0pt}host{\isachardot}{\kern0pt}sgv{\isacharunderscore}{\kern0pt}entR}\ \isavar{E}\ \isavar{ar}\ \isavar{ante}\ \isavar{X}\ \isavar{bnd}\ \isabound{{\isasymDelta}}\ {\isacharparenleft}{\kern0pt}\isactrlbold {\isasymnot}\isavar{R}\ \isactrlbold {\isasymcdot}\ \isabound{j}\ \isactrlbold {\isasymcdot}\ \isavar{x}\ \isactrlbold {\isasymor}\ \isaconst{trmAcc}\ \isavar{R}\ \isactrlbold {\isasymcdot}\ \isabound{j}{\isacharparenright}{\kern0pt}{\isasymrbrakk}\ {\isasymLongrightarrow}\ \isaconst{sri{\isacharunderscore}{\kern0pt}host{\isachardot}{\kern0pt}sgv{\isacharunderscore}{\kern0pt}entR}\ \isavar{E}\ \isavar{ar}\ \isavar{ante}\ \isavar{X}\ \isavar{bnd}\ \isavar{{\isasymGamma}}\ {\isacharparenleft}{\kern0pt}\isaconst{trmAcc}\ \isavar{R}\ \isactrlbold {\isasymcdot}\ \isavar{x}{\isacharparenright}{\kern0pt}}%
}%
\SNIP{SIGA-Paper-Statements:thm:sgv-TI+1-0}{%
\isakeywordONE{thm}\isamarkupfalse%
\ sgv{\isacharunderscore}{\kern0pt}TI%
\isanewline%
}%
\SNIP{SIGA-Paper-Statements:thm:sgv-TI+1-1}{%
\isa{{\isasymlbrakk}\isaconst{sgf{\isacharunderscore}{\kern0pt}hostG}\ \isavar{slt}\ \isavar{sR}\ \isavar{E}\ \isavar{ar}\ \isavar{lv}\ \isavar{ante}\ \isavar{X}\ \isavar{bnd}{\isacharsemicolon}{\kern0pt}\ \isaconst{wfcW}\ {\isacharparenleft}{\kern0pt}\isaconst{wftx}\ \isavar{E}{\isacharparenright}{\kern0pt}\ \isavar{{\isasymGamma}}{\isacharsemicolon}{\kern0pt}\ \isaconst{Syntax{\isacharunderscore}{\kern0pt}Term{\isachardot}{\kern0pt}closed}\ \isavar{R}{\isacharsemicolon}{\kern0pt}\ \isaconst{wft}\ \isavar{R}{\isacharsemicolon}{\kern0pt}\ \isaconst{wftx}\ \isavar{E}\ \isavar{c}{\isacharsemicolon}{\kern0pt}\ \isaconst{prf{\isacharunderscore}{\kern0pt}derives{\isachardot}{\kern0pt}entails}\ {\isacharparenleft}{\kern0pt}\isaconst{sri{\isacharunderscore}{\kern0pt}host{\isachardot}{\kern0pt}sri{\isacharunderscore}{\kern0pt}derives}\ \isavar{E}\ \isavar{ar}\ \isavar{ante}\ \isavar{X}\ \isavar{bnd}{\isacharparenright}{\kern0pt}\ \isavar{{\isasymGamma}}\ {\isacharparenleft}{\kern0pt}\isaconst{trmAcc}\ \isavar{R}\ \isactrlbold {\isasymcdot}\ \isavar{x}{\isacharparenright}{\kern0pt}{\isacharsemicolon}{\kern0pt}\ \isaconst{prf{\isacharunderscore}{\kern0pt}derives{\isachardot}{\kern0pt}entails}\ {\isacharparenleft}{\kern0pt}\isaconst{sri{\isacharunderscore}{\kern0pt}host{\isachardot}{\kern0pt}sri{\isacharunderscore}{\kern0pt}derives}\ \isavar{E}\ \isavar{ar}\ \isavar{ante}\ \isavar{X}\ \isavar{bnd}{\isacharparenright}{\kern0pt}\ \isavar{{\isasymGamma}}\ {\isacharparenleft}{\kern0pt}\isavar{x}\ \isactrlbold N{\isacharparenright}{\kern0pt}{\isacharsemicolon}{\kern0pt}\ {\isasymAnd}\isabound{{\isasymDelta}}\ \isabound{z}{\isachardot}{\kern0pt}\ {\isasymlbrakk}\isaconst{wfcW}\ {\isacharparenleft}{\kern0pt}\isaconst{wftx}\ \isavar{E}{\isacharparenright}{\kern0pt}\ \isabound{{\isasymDelta}}{\isacharsemicolon}{\kern0pt}\ {\isasymAnd}\isabound{{\isasymphi}}{\isachardot}{\kern0pt}\ \isaconst{prf{\isacharunderscore}{\kern0pt}derives{\isachardot}{\kern0pt}entails}\ {\isacharparenleft}{\kern0pt}\isaconst{sri{\isacharunderscore}{\kern0pt}host{\isachardot}{\kern0pt}sri{\isacharunderscore}{\kern0pt}derives}\ \isavar{E}\ \isavar{ar}\ \isavar{ante}\ \isavar{X}\ \isavar{bnd}{\isacharparenright}{\kern0pt}\ \isavar{{\isasymGamma}}\ \isabound{{\isasymphi}}\ {\isasymLongrightarrow}\ \isaconst{prf{\isacharunderscore}{\kern0pt}derives{\isachardot}{\kern0pt}entails}\ {\isacharparenleft}{\kern0pt}\isaconst{sri{\isacharunderscore}{\kern0pt}host{\isachardot}{\kern0pt}sri{\isacharunderscore}{\kern0pt}derives}\ \isavar{E}\ \isavar{ar}\ \isavar{ante}\ \isavar{X}\ \isavar{bnd}{\isacharparenright}{\kern0pt}\ \isabound{{\isasymDelta}}\ \isabound{{\isasymphi}}{\isacharsemicolon}{\kern0pt}\ \isaconst{wft}\ \isabound{z}{\isacharsemicolon}{\kern0pt}\ \isaconst{prf{\isacharunderscore}{\kern0pt}derives{\isachardot}{\kern0pt}entails}\ {\isacharparenleft}{\kern0pt}\isaconst{sri{\isacharunderscore}{\kern0pt}host{\isachardot}{\kern0pt}sri{\isacharunderscore}{\kern0pt}derives}\ \isavar{E}\ \isavar{ar}\ \isavar{ante}\ \isavar{X}\ \isavar{bnd}{\isacharparenright}{\kern0pt}\ \isabound{{\isasymDelta}}\ {\isacharparenleft}{\kern0pt}\isabound{z}\ \isactrlbold N{\isacharparenright}{\kern0pt}{\isacharsemicolon}{\kern0pt}\ \isaconst{prf{\isacharunderscore}{\kern0pt}derives{\isachardot}{\kern0pt}entails}\ {\isacharparenleft}{\kern0pt}\isaconst{sri{\isacharunderscore}{\kern0pt}host{\isachardot}{\kern0pt}sri{\isacharunderscore}{\kern0pt}derives}\ \isavar{E}\ \isavar{ar}\ \isavar{ante}\ \isavar{X}\ \isavar{bnd}{\isacharparenright}{\kern0pt}\ \isabound{{\isasymDelta}}\ {\isacharparenleft}{\kern0pt}\isactrlbold A\ \isactrlbold {\isasymcdot}\ {\isacharparenleft}{\kern0pt}\isactrlbold {\isasymlambda}{\isacharparenleft}{\kern0pt}\isactrlbold {\isasymnot}\isavar{R}\ \isactrlbold {\isasymcdot}\ \isactrlbold v\isactrlsub {\isadigit{0}}\ \isactrlbold {\isasymcdot}\ {\isacharparenleft}{\kern0pt}{\isasymupharpoonleft}\isabound{z}{\isacharparenright}{\kern0pt}\ \isactrlbold {\isasymor}\ \isavar{c}{\isacharparenright}{\kern0pt}{\isacharparenright}{\kern0pt}{\isacharparenright}{\kern0pt}{\isasymrbrakk}\ {\isasymLongrightarrow}\ \isaconst{prf{\isacharunderscore}{\kern0pt}derives{\isachardot}{\kern0pt}entails}\ {\isacharparenleft}{\kern0pt}\isaconst{sri{\isacharunderscore}{\kern0pt}host{\isachardot}{\kern0pt}sri{\isacharunderscore}{\kern0pt}derives}\ \isavar{E}\ \isavar{ar}\ \isavar{ante}\ \isavar{X}\ \isavar{bnd}{\isacharparenright}{\kern0pt}\ \isabound{{\isasymDelta}}\ {\isacharparenleft}{\kern0pt}\isaconst{bsub}\ \isabound{z}\ \isavar{c}{\isacharparenright}{\kern0pt}{\isasymrbrakk}\ {\isasymLongrightarrow}\ \isaconst{prf{\isacharunderscore}{\kern0pt}derives{\isachardot}{\kern0pt}entails}\ {\isacharparenleft}{\kern0pt}\isaconst{sri{\isacharunderscore}{\kern0pt}host{\isachardot}{\kern0pt}sri{\isacharunderscore}{\kern0pt}derives}\ \isavar{E}\ \isavar{ar}\ \isavar{ante}\ \isavar{X}\ \isavar{bnd}{\isacharparenright}{\kern0pt}\ \isavar{{\isasymGamma}}\ {\isacharparenleft}{\kern0pt}\isaconst{bsub}\ \isavar{x}\ \isavar{c}{\isacharparenright}{\kern0pt}}%
}%
\SNIP{SIGA-Paper-Statements:thm:sgv-g-IH+1-0}{%
\isakeywordONE{thm}\isamarkupfalse%
\ sgv{\isacharunderscore}{\kern0pt}g{\isacharunderscore}{\kern0pt}IH%
\isanewline%
}%
\SNIP{SIGA-Paper-Statements:thm:sgv-g-IH+1-1}{%
\isa{{\isasymlbrakk}\isaconst{sgf{\isacharunderscore}{\kern0pt}hostG}\ \isavar{slt}\ \isavar{sR}\ \isavar{E}\ \isavar{ar}\ \isavar{lv}\ \isavar{ante}\ \isavar{X}\ \isavar{bnd}{\isacharsemicolon}{\kern0pt}\ \isaconst{prf{\isacharunderscore}{\kern0pt}derives{\isachardot}{\kern0pt}entails}\ {\isacharparenleft}{\kern0pt}\isaconst{sri{\isacharunderscore}{\kern0pt}host{\isachardot}{\kern0pt}sri{\isacharunderscore}{\kern0pt}derives}\ \isavar{E}\ \isavar{ar}\ \isavar{ante}\ \isavar{X}\ \isavar{bnd}{\isacharparenright}{\kern0pt}\ \isavar{{\isasymGamma}}\ {\isacharparenleft}{\kern0pt}\isactrlbold A\ \isactrlbold {\isasymcdot}\ {\isacharparenleft}{\kern0pt}\isactrlbold {\isasymlambda}{\isacharparenleft}{\kern0pt}\isactrlbold {\isasymnot}\isavar{R}\ \isactrlbold {\isasymcdot}\ \isactrlbold v\isactrlsub {\isadigit{0}}\ \isactrlbold {\isasymcdot}\ {\isacharparenleft}{\kern0pt}{\isasymupharpoonleft}\isavar{z}{\isacharparenright}{\kern0pt}\ \isactrlbold {\isasymor}\ \isavar{c}{\isacharparenright}{\kern0pt}{\isacharparenright}{\kern0pt}{\isacharparenright}{\kern0pt}{\isacharsemicolon}{\kern0pt}\ \isaconst{Syntax{\isacharunderscore}{\kern0pt}Term{\isachardot}{\kern0pt}closed}\ \isavar{R}{\isacharsemicolon}{\kern0pt}\ \isaconst{prf{\isacharunderscore}{\kern0pt}derives{\isachardot}{\kern0pt}entails}\ {\isacharparenleft}{\kern0pt}\isaconst{sri{\isacharunderscore}{\kern0pt}host{\isachardot}{\kern0pt}sri{\isacharunderscore}{\kern0pt}derives}\ \isavar{E}\ \isavar{ar}\ \isavar{ante}\ \isavar{X}\ \isavar{bnd}{\isacharparenright}{\kern0pt}\ \isavar{{\isasymGamma}}\ {\isacharparenleft}{\kern0pt}\isavar{R}\ \isactrlbold {\isasymcdot}\ \isavar{y}\ \isactrlbold {\isasymcdot}\ \isavar{z}{\isacharparenright}{\kern0pt}{\isacharsemicolon}{\kern0pt}\ \isaconst{prf{\isacharunderscore}{\kern0pt}derives{\isachardot}{\kern0pt}entails}\ {\isacharparenleft}{\kern0pt}\isaconst{sri{\isacharunderscore}{\kern0pt}host{\isachardot}{\kern0pt}sri{\isacharunderscore}{\kern0pt}derives}\ \isavar{E}\ \isavar{ar}\ \isavar{ante}\ \isavar{X}\ \isavar{bnd}{\isacharparenright}{\kern0pt}\ \isavar{{\isasymGamma}}\ {\isacharparenleft}{\kern0pt}\isavar{y}\ \isactrlbold N{\isacharparenright}{\kern0pt}{\isasymrbrakk}\ {\isasymLongrightarrow}\ \isaconst{prf{\isacharunderscore}{\kern0pt}derives{\isachardot}{\kern0pt}entails}\ {\isacharparenleft}{\kern0pt}\isaconst{sri{\isacharunderscore}{\kern0pt}host{\isachardot}{\kern0pt}sri{\isacharunderscore}{\kern0pt}derives}\ \isavar{E}\ \isavar{ar}\ \isavar{ante}\ \isavar{X}\ \isavar{bnd}{\isacharparenright}{\kern0pt}\ \isavar{{\isasymGamma}}\ {\isacharparenleft}{\kern0pt}\isaconst{bsub}\ \isavar{y}\ \isavar{c}{\isacharparenright}{\kern0pt}}%
}%
\SNIP{SIGA-Paper-Statements:thm:sgv-LgenR+1-0}{%
\isakeywordONE{thm}\isamarkupfalse%
\ sgv{\isacharunderscore}{\kern0pt}LgenR%
\isanewline%
}%
\SNIP{SIGA-Paper-Statements:thm:sgv-LgenR+1-1}{%
\isa{{\isasymlbrakk}\isaconst{sgf{\isacharunderscore}{\kern0pt}hostG}\ \isavar{slt}\ \isavar{sR}\ \isavar{E}\ \isavar{ar}\ \isavar{lv}\ \isavar{ante}\ \isavar{X}\ \isavar{bnd}{\isacharsemicolon}{\kern0pt}\ \isaconst{wfcW}\ {\isacharparenleft}{\kern0pt}\isaconst{wftx}\ \isavar{E}{\isacharparenright}{\kern0pt}\ \isavar{{\isasymGamma}}{\isacharsemicolon}{\kern0pt}\ \isaconst{sri{\isacharunderscore}{\kern0pt}host{\isachardot}{\kern0pt}sgv{\isacharunderscore}{\kern0pt}entR}\ \isavar{E}\ \isavar{ar}\ \isavar{ante}\ \isavar{X}\ \isavar{bnd}\ \isavar{{\isasymGamma}}\ {\isacharparenleft}{\kern0pt}\isavar{c}\ \isactrlbold N{\isacharparenright}{\kern0pt}{\isacharsemicolon}{\kern0pt}\ \isaconst{sri{\isacharunderscore}{\kern0pt}host{\isachardot}{\kern0pt}sgv{\isacharunderscore}{\kern0pt}entR}\ \isavar{E}\ \isavar{ar}\ \isavar{ante}\ \isavar{X}\ \isavar{bnd}\ \isavar{{\isasymGamma}}\ {\isacharparenleft}{\kern0pt}\isavar{d}\ \isactrlbold N{\isacharparenright}{\kern0pt}{\isacharsemicolon}{\kern0pt}\ \isaconst{sri{\isacharunderscore}{\kern0pt}host{\isachardot}{\kern0pt}sgv{\isacharunderscore}{\kern0pt}entR}\ \isavar{E}\ \isavar{ar}\ \isavar{ante}\ \isavar{X}\ \isavar{bnd}\ \isavar{{\isasymGamma}}\ {\isacharparenleft}{\kern0pt}\isaconst{vAcc}\ \isactrlbold {\isasymcdot}\ \isavar{d}{\isacharparenright}{\kern0pt}{\isacharsemicolon}{\kern0pt}\ {\isasymAnd}\isabound{{\isasymDelta}}\ \isabound{c{\isacharprime}{\kern0pt}}\ \isabound{e{\isacharprime}{\kern0pt}}{\isachardot}{\kern0pt}\ {\isasymlbrakk}\isaconst{wfcW}\ {\isacharparenleft}{\kern0pt}\isaconst{wftx}\ \isavar{E}{\isacharparenright}{\kern0pt}\ \isabound{{\isasymDelta}}{\isacharsemicolon}{\kern0pt}\ \isaconst{sgf{\isacharunderscore}{\kern0pt}hostG{\isachardot}{\kern0pt}sgv{\isacharunderscore}{\kern0pt}ext}\ \isavar{E}\ \isavar{ar}\ \isavar{ante}\ \isavar{X}\ \isavar{bnd}\ \isavar{{\isasymGamma}}\ \isabound{{\isasymDelta}}{\isacharsemicolon}{\kern0pt}\ \isaconst{sri{\isacharunderscore}{\kern0pt}host{\isachardot}{\kern0pt}sgv{\isacharunderscore}{\kern0pt}entR}\ \isavar{E}\ \isavar{ar}\ \isavar{ante}\ \isavar{X}\ \isavar{bnd}\ \isabound{{\isasymDelta}}\ {\isacharparenleft}{\kern0pt}\isabound{c{\isacharprime}{\kern0pt}}\ \isactrlbold N{\isacharparenright}{\kern0pt}{\isacharsemicolon}{\kern0pt}\ \isaconst{sri{\isacharunderscore}{\kern0pt}host{\isachardot}{\kern0pt}sgv{\isacharunderscore}{\kern0pt}entR}\ \isavar{E}\ \isavar{ar}\ \isavar{ante}\ \isavar{X}\ \isavar{bnd}\ \isabound{{\isasymDelta}}\ {\isacharparenleft}{\kern0pt}\isaconst{vOp}\ \isactrlbold {\isasymcdot}\ \isabound{c{\isacharprime}{\kern0pt}}\ \isactrlbold {\isasymcdot}\ \isavar{c}{\isacharparenright}{\kern0pt}{\isacharsemicolon}{\kern0pt}\ \isaconst{sri{\isacharunderscore}{\kern0pt}host{\isachardot}{\kern0pt}sgv{\isacharunderscore}{\kern0pt}entR}\ \isavar{E}\ \isavar{ar}\ \isavar{ante}\ \isavar{X}\ \isavar{bnd}\ \isabound{{\isasymDelta}}\ {\isacharparenleft}{\kern0pt}\isabound{e{\isacharprime}{\kern0pt}}\ \isactrlbold N{\isacharparenright}{\kern0pt}{\isacharsemicolon}{\kern0pt}\ \isaconst{sri{\isacharunderscore}{\kern0pt}host{\isachardot}{\kern0pt}sgv{\isacharunderscore}{\kern0pt}entR}\ \isavar{E}\ \isavar{ar}\ \isavar{ante}\ \isavar{X}\ \isavar{bnd}\ \isabound{{\isasymDelta}}\ {\isacharparenleft}{\kern0pt}\isaconst{vAcc}\ \isactrlbold {\isasymcdot}\ \isabound{e{\isacharprime}{\kern0pt}}{\isacharparenright}{\kern0pt}{\isasymrbrakk}\ {\isasymLongrightarrow}\ \isaconst{sri{\isacharunderscore}{\kern0pt}host{\isachardot}{\kern0pt}sgv{\isacharunderscore}{\kern0pt}entR}\ \isavar{E}\ \isavar{ar}\ \isavar{ante}\ \isavar{X}\ \isavar{bnd}\ \isabound{{\isasymDelta}}\ {\isacharparenleft}{\kern0pt}\isaconst{RC}\ \isabound{c{\isacharprime}{\kern0pt}}\ \isabound{e{\isacharprime}{\kern0pt}}{\isacharparenright}{\kern0pt}{\isasymrbrakk}\ {\isasymLongrightarrow}\ \isaconst{sri{\isacharunderscore}{\kern0pt}host{\isachardot}{\kern0pt}sgv{\isacharunderscore}{\kern0pt}entR}\ \isavar{E}\ \isavar{ar}\ \isavar{ante}\ \isavar{X}\ \isavar{bnd}\ \isavar{{\isasymGamma}}\ {\isacharparenleft}{\kern0pt}\isaconst{RC}\ \isavar{c}\ \isavar{d}{\isacharparenright}{\kern0pt}}%
}%
\SNIP{SIGA-Paper-Statements:thm:sgv-TI-R+1-0}{%
\isakeywordONE{thm}\isamarkupfalse%
\ sgv{\isacharunderscore}{\kern0pt}TI{\isacharunderscore}{\kern0pt}R%
\isanewline%
}%
\SNIP{SIGA-Paper-Statements:thm:sgv-TI-R+1-1}{%
\isa{{\isasymlbrakk}\isaconst{sgf{\isacharunderscore}{\kern0pt}hostG}\ \isavar{slt}\ \isavar{sR}\ \isavar{E}\ \isavar{ar}\ \isavar{lv}\ \isavar{ante}\ \isavar{X}\ \isavar{bnd}{\isacharsemicolon}{\kern0pt}\ \isaconst{wfcW}\ {\isacharparenleft}{\kern0pt}\isaconst{wftx}\ \isavar{E}{\isacharparenright}{\kern0pt}\ \isavar{{\isasymGamma}}{\isacharsemicolon}{\kern0pt}\ \isaconst{Syntax{\isacharunderscore}{\kern0pt}Term{\isachardot}{\kern0pt}closed}\ \isavar{R}{\isacharsemicolon}{\kern0pt}\ \isaconst{wft}\ \isavar{R}{\isacharsemicolon}{\kern0pt}\ \isaconst{wft}\ \isavar{c}{\isacharsemicolon}{\kern0pt}\ \isaconst{sri{\isacharunderscore}{\kern0pt}host{\isachardot}{\kern0pt}sgv{\isacharunderscore}{\kern0pt}entR}\ \isavar{E}\ \isavar{ar}\ \isavar{ante}\ \isavar{X}\ \isavar{bnd}\ \isavar{{\isasymGamma}}\ {\isacharparenleft}{\kern0pt}\isaconst{trmAcc}\ \isavar{R}\ \isactrlbold {\isasymcdot}\ \isavar{x}{\isacharparenright}{\kern0pt}{\isacharsemicolon}{\kern0pt}\ \isaconst{sri{\isacharunderscore}{\kern0pt}host{\isachardot}{\kern0pt}sgv{\isacharunderscore}{\kern0pt}entR}\ \isavar{E}\ \isavar{ar}\ \isavar{ante}\ \isavar{X}\ \isavar{bnd}\ \isavar{{\isasymGamma}}\ {\isacharparenleft}{\kern0pt}\isavar{x}\ \isactrlbold N{\isacharparenright}{\kern0pt}{\isacharsemicolon}{\kern0pt}\ {\isasymAnd}\isabound{{\isasymDelta}}\ \isabound{z}{\isachardot}{\kern0pt}\ {\isasymlbrakk}\isaconst{wfcW}\ {\isacharparenleft}{\kern0pt}\isaconst{wftx}\ \isavar{E}{\isacharparenright}{\kern0pt}\ \isabound{{\isasymDelta}}{\isacharsemicolon}{\kern0pt}\ \isaconst{sgf{\isacharunderscore}{\kern0pt}hostG{\isachardot}{\kern0pt}sgv{\isacharunderscore}{\kern0pt}ext}\ \isavar{E}\ \isavar{ar}\ \isavar{ante}\ \isavar{X}\ \isavar{bnd}\ \isavar{{\isasymGamma}}\ \isabound{{\isasymDelta}}{\isacharsemicolon}{\kern0pt}\ \isaconst{sri{\isacharunderscore}{\kern0pt}host{\isachardot}{\kern0pt}sgv{\isacharunderscore}{\kern0pt}entR}\ \isavar{E}\ \isavar{ar}\ \isavar{ante}\ \isavar{X}\ \isavar{bnd}\ \isabound{{\isasymDelta}}\ {\isacharparenleft}{\kern0pt}\isabound{z}\ \isactrlbold N{\isacharparenright}{\kern0pt}{\isacharsemicolon}{\kern0pt}\ \isaconst{sri{\isacharunderscore}{\kern0pt}host{\isachardot}{\kern0pt}sgv{\isacharunderscore}{\kern0pt}entR}\ \isavar{E}\ \isavar{ar}\ \isavar{ante}\ \isavar{X}\ \isavar{bnd}\ \isabound{{\isasymDelta}}\ {\isacharparenleft}{\kern0pt}\isactrlbold A\ \isactrlbold {\isasymcdot}\ {\isacharparenleft}{\kern0pt}\isactrlbold {\isasymlambda}{\isacharparenleft}{\kern0pt}\isactrlbold {\isasymnot}\isavar{R}\ \isactrlbold {\isasymcdot}\ \isactrlbold v\isactrlsub {\isadigit{0}}\ \isactrlbold {\isasymcdot}\ {\isacharparenleft}{\kern0pt}{\isasymupharpoonleft}\isabound{z}{\isacharparenright}{\kern0pt}\ \isactrlbold {\isasymor}\ \isavar{c}{\isacharparenright}{\kern0pt}{\isacharparenright}{\kern0pt}{\isacharparenright}{\kern0pt}{\isasymrbrakk}\ {\isasymLongrightarrow}\ \isaconst{sri{\isacharunderscore}{\kern0pt}host{\isachardot}{\kern0pt}sgv{\isacharunderscore}{\kern0pt}entR}\ \isavar{E}\ \isavar{ar}\ \isavar{ante}\ \isavar{X}\ \isavar{bnd}\ \isabound{{\isasymDelta}}\ {\isacharparenleft}{\kern0pt}\isaconst{bsub}\ \isabound{z}\ \isavar{c}{\isacharparenright}{\kern0pt}{\isasymrbrakk}\ {\isasymLongrightarrow}\ \isaconst{sri{\isacharunderscore}{\kern0pt}host{\isachardot}{\kern0pt}sgv{\isacharunderscore}{\kern0pt}entR}\ \isavar{E}\ \isavar{ar}\ \isavar{ante}\ \isavar{X}\ \isavar{bnd}\ \isavar{{\isasymGamma}}\ {\isacharparenleft}{\kern0pt}\isaconst{bsub}\ \isavar{x}\ \isavar{c}{\isacharparenright}{\kern0pt}}%
}%
\SNIP{SIGA-Paper-Statements:context:sri-tab-re+8-0}{%
\isakeywordONE{context}\isamarkupfalse%
\ sri{\isacharunderscore}{\kern0pt}tab{\isacharunderscore}{\kern0pt}re%
}%
\SNIP{SIGA-Paper-Statements:thm:sgm-n2pr-der+1-0}{%
\isakeywordONE{thm}\isamarkupfalse%
\ sgm{\isacharunderscore}{\kern0pt}n{\isadigit{2}}pr{\isacharunderscore}{\kern0pt}der%
\isanewline%
}%
\SNIP{SIGA-Paper-Statements:thm:sgm-n2pr-der+1-1}{%
\isa{{\isasymlbrakk}\isaconst{sri{\isacharunderscore}{\kern0pt}tab{\isacharunderscore}{\kern0pt}re}\ \isavar{slt}\ \isavar{sR}\ \isavar{E}\ \isavar{ar}\ \isavar{lv}\ \isavar{ante}\ \isavar{arC}\ \isavar{anteC}{\isacharsemicolon}{\kern0pt}\ \isaconst{sri{\isacharunderscore}{\kern0pt}host}\ \isavar{slt}\ \isavar{sR}\ \isavar{E}\ \isavar{ar}\ \isavar{lv}\ \isavar{ante}\ \isavar{X}{\isacharsemicolon}{\kern0pt}\ \isaconst{n{\isadigit{2}}pr}\ {\isacharparenleft}{\kern0pt}{\isasymlambda}\isabound{x}\ \isabound{y}{\isachardot}{\kern0pt}\ {\isasymlbrace}\isaconst{try{\isacharunderscore}{\kern0pt}rule}\ \isavar{X}\ \isabound{x}\ \isabound{y}{\isasymrbrace}{\isacharparenright}{\kern0pt}{\isasymrbrakk}\ {\isasymLongrightarrow}\ \isaconst{n{\isadigit{2}}pr}\ {\isacharparenleft}{\kern0pt}{\isasymlambda}\isabound{x}\ \isabound{y}{\isachardot}{\kern0pt}\ {\isasymlbrace}\isaconst{try{\isacharunderscore}{\kern0pt}rule}\ {\isacharparenleft}{\kern0pt}\isaconst{sri{\isacharunderscore}{\kern0pt}host{\isachardot}{\kern0pt}sri{\isacharunderscore}{\kern0pt}derives}\ \isavar{E}\ \isavar{ar}\ \isavar{ante}\ \isavar{X}\ {\isacharparenleft}{\kern0pt}{\isasymlambda}{\isacharunderscore}{\kern0pt}\ {\isacharunderscore}{\kern0pt}{\isachardot}{\kern0pt}\ {\isacharbrackleft}{\kern0pt}{\isacharbrackright}{\kern0pt}{\isacharparenright}{\kern0pt}{\isacharparenright}{\kern0pt}\ \isabound{x}\ \isabound{y}{\isasymrbrace}{\isacharparenright}{\kern0pt}}%
}%
\SNIP{SIGA-Paper-Statements:thm:sgm-gfix-n2pr-der+1-0}{%
\isakeywordONE{thm}\isamarkupfalse%
\ sgm{\isacharunderscore}{\kern0pt}gfix{\isacharunderscore}{\kern0pt}n{\isadigit{2}}pr{\isacharunderscore}{\kern0pt}der%
\isanewline%
}%
\SNIP{SIGA-Paper-Statements:thm:sgm-gfix-n2pr-der+1-1}{%
\isa{\isaconst{sri{\isacharunderscore}{\kern0pt}tab{\isacharunderscore}{\kern0pt}re}\ \isavar{slt}\ \isavar{sR}\ \isavar{E}\ \isavar{ar}\ \isavar{lv}\ \isavar{ante}\ \isavar{arC}\ \isavar{anteC}\ {\isasymLongrightarrow}\ \isaconst{n{\isadigit{2}}pr}\ {\isacharparenleft}{\kern0pt}{\isasymlambda}\isabound{x}\ \isabound{y}{\isachardot}{\kern0pt}\ {\isasymlbrace}\isaconst{try{\isacharunderscore}{\kern0pt}rule}\ {\isacharparenleft}{\kern0pt}\isaconst{sri{\isacharunderscore}{\kern0pt}host{\isachardot}{\kern0pt}sri{\isacharunderscore}{\kern0pt}derives}\ \isavar{E}\ \isavar{ar}\ \isavar{ante}\ {\isacharparenleft}{\kern0pt}\isaconst{sri{\isacharunderscore}{\kern0pt}tab{\isachardot}{\kern0pt}sgf{\isacharunderscore}{\kern0pt}gfix}\ \isavar{E}\ \isavar{ar}{\isacharparenright}{\kern0pt}\ {\isacharparenleft}{\kern0pt}{\isasymlambda}{\isacharunderscore}{\kern0pt}\ {\isacharunderscore}{\kern0pt}{\isachardot}{\kern0pt}\ {\isacharbrackleft}{\kern0pt}{\isacharbrackright}{\kern0pt}{\isacharparenright}{\kern0pt}{\isacharparenright}{\kern0pt}\ \isabound{x}\ \isabound{y}{\isasymrbrace}{\isacharparenright}{\kern0pt}}%
}%
\SNIP{SIGA-Paper-Statements:thm:sgm-der-pr+1-0}{%
\isakeywordONE{thm}\isamarkupfalse%
\ sgm{\isacharunderscore}{\kern0pt}der{\isacharunderscore}{\kern0pt}pr%
\isanewline%
}%
\SNIP{SIGA-Paper-Statements:thm:sgm-der-pr+1-1}{%
\isa{{\isasymlbrakk}\isaconst{sri{\isacharunderscore}{\kern0pt}tab{\isacharunderscore}{\kern0pt}re}\ \isavar{slt}\ \isavar{sR}\ \isavar{E}\ \isavar{ar}\ \isavar{lv}\ \isavar{ante}\ \isavar{arC}\ \isavar{anteC}{\isacharsemicolon}{\kern0pt}\ \isaconst{sri{\isacharunderscore}{\kern0pt}host}\ \isavar{slt}\ \isavar{sR}\ \isavar{E}\ \isavar{ar}\ \isavar{lv}\ \isavar{ante}\ \isavar{X}{\isacharsemicolon}{\kern0pt}\ \isaconst{n{\isadigit{2}}pr}\ {\isacharparenleft}{\kern0pt}{\isasymlambda}\isabound{x}\ \isabound{y}{\isachardot}{\kern0pt}\ {\isasymlbrace}\isaconst{try{\isacharunderscore}{\kern0pt}rule}\ \isavar{X}\ \isabound{x}\ \isabound{y}{\isasymrbrace}{\isacharparenright}{\kern0pt}{\isacharsemicolon}{\kern0pt}\ \isaconst{n{\isadigit{2}}pr}\ {\isacharparenleft}{\kern0pt}{\isasymlambda}\isabound{x}\ \isabound{y}{\isachardot}{\kern0pt}\ {\isasymlbrace}\isavar{P}\ \isabound{x}\ \isabound{y}{\isasymrbrace}{\isacharparenright}{\kern0pt}{\isacharsemicolon}{\kern0pt}\ \isaconst{n{\isadigit{2}}pr}\ {\isacharparenleft}{\kern0pt}{\isasymlambda}\isabound{x}\ \isabound{y}{\isachardot}{\kern0pt}\ {\isasymlbrace}\isavar{H}\ \isabound{x}\ \isabound{y}{\isasymrbrace}{\isacharparenright}{\kern0pt}{\isacharsemicolon}{\kern0pt}\ \isaconst{n{\isadigit{2}}pr}\ {\isacharparenleft}{\kern0pt}{\isasymlambda}\isabound{x}\ \isabound{y}{\isachardot}{\kern0pt}\ {\isasymlbrace}\isavar{c}\ \isabound{x}\ \isabound{y}{\isasymrbrace}{\isacharparenright}{\kern0pt}{\isasymrbrakk}\ {\isasymLongrightarrow}\ \isaconst{n{\isadigit{2}}pr}\ {\isacharparenleft}{\kern0pt}{\isasymlambda}\isabound{x}\ \isabound{y}{\isachardot}{\kern0pt}\ {\isasymlbrace}\isaconst{sri{\isacharunderscore}{\kern0pt}host{\isachardot}{\kern0pt}sri{\isacharunderscore}{\kern0pt}derives}\ \isavar{E}\ \isavar{ar}\ \isavar{ante}\ \isavar{X}\ {\isacharparenleft}{\kern0pt}{\isasymlambda}{\isacharunderscore}{\kern0pt}\ {\isacharunderscore}{\kern0pt}{\isachardot}{\kern0pt}\ {\isacharbrackleft}{\kern0pt}{\isacharbrackright}{\kern0pt}{\isacharparenright}{\kern0pt}\ {\isacharparenleft}{\kern0pt}\isavar{P}\ \isabound{x}\ \isabound{y}{\isacharparenright}{\kern0pt}\ {\isacharparenleft}{\kern0pt}\isavar{H}\ \isabound{x}\ \isabound{y}{\isacharparenright}{\kern0pt}\ {\isacharparenleft}{\kern0pt}\isavar{c}\ \isabound{x}\ \isabound{y}{\isacharparenright}{\kern0pt}{\isasymrbrace}{\isacharparenright}{\kern0pt}}%
}%
\SNIP{SIGA-Paper-Statements:thm:sgm-gfix-host+1-0}{%
\isakeywordONE{thm}\isamarkupfalse%
\ sgm{\isacharunderscore}{\kern0pt}gfix{\isacharunderscore}{\kern0pt}host%
\isanewline%
}%
\SNIP{SIGA-Paper-Statements:thm:sgm-gfix-host+1-1}{%
\isa{\isaconst{sri{\isacharunderscore}{\kern0pt}tab{\isacharunderscore}{\kern0pt}re}\ \isavar{slt}\ \isavar{sR}\ \isavar{E}\ \isavar{ar}\ \isavar{lv}\ \isavar{ante}\ \isavar{arC}\ \isavar{anteC}\ {\isasymLongrightarrow}\ \isaconst{sri{\isacharunderscore}{\kern0pt}host}\ \isavar{slt}\ \isavar{sR}\ \isavar{E}\ \isavar{ar}\ \isavar{lv}\ \isavar{ante}\ {\isacharparenleft}{\kern0pt}\isaconst{sri{\isacharunderscore}{\kern0pt}tab{\isachardot}{\kern0pt}sgf{\isacharunderscore}{\kern0pt}gfix}\ \isavar{E}\ \isavar{ar}{\isacharparenright}{\kern0pt}}%
}%
\SNIP{SIGA-Paper-Statements:thm:sgm-primrec-gfix-iff+1-0}{%
\isakeywordONE{thm}\isamarkupfalse%
\ sgm{\isacharunderscore}{\kern0pt}primrec{\isacharunderscore}{\kern0pt}gfix{\isacharunderscore}{\kern0pt}iff%
\isanewline%
}%
\SNIP{SIGA-Paper-Statements:thm:sgm-primrec-gfix-iff+1-1}{%
\isa{\isaconst{sri{\isacharunderscore}{\kern0pt}tab{\isacharunderscore}{\kern0pt}re}\ \isavar{slt}\ \isavar{sR}\ \isavar{E}\ \isavar{ar}\ \isavar{lv}\ \isavar{ante}\ \isavar{arC}\ \isavar{anteC}\ {\isasymLongrightarrow}\ \isaconst{sri{\isacharunderscore}{\kern0pt}tab{\isacharunderscore}{\kern0pt}re{\isachardot}{\kern0pt}sgm{\isacharunderscore}{\kern0pt}primrec{\isacharunderscore}{\kern0pt}gfix}\ \isavar{E}\ \isavar{ar}\ \isavar{P}\ \isavar{{\isasymGamma}}\ \isavar{c}\ {\isacharequal}{\kern0pt}\ \isaconst{sri{\isacharunderscore}{\kern0pt}tab{\isachardot}{\kern0pt}sgf{\isacharunderscore}{\kern0pt}gfix}\ \isavar{E}\ \isavar{ar}\ \isavar{P}\ \isavar{{\isasymGamma}}\ \isavar{c}}%
}%
\SNIP{SIGA-Paper-Statements:thm:sgm-gfix-entails-re+1-0}{%
\isakeywordONE{thm}\isamarkupfalse%
\ sgm{\isacharunderscore}{\kern0pt}gfix{\isacharunderscore}{\kern0pt}entails{\isacharunderscore}{\kern0pt}re%
\isanewline%
}%
\SNIP{SIGA-Paper-Statements:thm:sgm-gfix-entails-re+1-1}{%
\isa{\isaconst{sri{\isacharunderscore}{\kern0pt}tab{\isacharunderscore}{\kern0pt}re}\ \isavar{slt}\ \isavar{sR}\ \isavar{E}\ \isavar{ar}\ \isavar{lv}\ \isavar{ante}\ \isavar{arC}\ \isavar{anteC}\ {\isasymLongrightarrow}\ \isaconst{renp}\ {\isacharparenleft}{\kern0pt}{\isasymlambda}\isabound{z}{\isachardot}{\kern0pt}\ \isaconst{prf{\isacharunderscore}{\kern0pt}derives{\isachardot}{\kern0pt}entails}\ {\isacharparenleft}{\kern0pt}\isaconst{sri{\isacharunderscore}{\kern0pt}host{\isachardot}{\kern0pt}sri{\isacharunderscore}{\kern0pt}derives}\ \isavar{E}\ \isavar{ar}\ \isavar{ante}\ {\isacharparenleft}{\kern0pt}\isaconst{sri{\isacharunderscore}{\kern0pt}tab{\isachardot}{\kern0pt}sgf{\isacharunderscore}{\kern0pt}gfix}\ \isavar{E}\ \isavar{ar}{\isacharparenright}{\kern0pt}\ {\isacharparenleft}{\kern0pt}{\isasymlambda}{\isacharunderscore}{\kern0pt}\ {\isacharunderscore}{\kern0pt}{\isachardot}{\kern0pt}\ {\isacharbrackleft}{\kern0pt}{\isacharbrackright}{\kern0pt}{\isacharparenright}{\kern0pt}{\isacharparenright}{\kern0pt}\ {\isacharparenleft}{\kern0pt}\isaconst{decode}\ {\isacharparenleft}{\kern0pt}\isaconst{cpx}\ \isabound{z}{\isacharparenright}{\kern0pt}{\isacharparenright}{\kern0pt}\ {\isacharparenleft}{\kern0pt}\isaconst{decode}\ {\isacharparenleft}{\kern0pt}\isaconst{cpy}\ \isabound{z}{\isacharparenright}{\kern0pt}{\isacharparenright}{\kern0pt}{\isacharparenright}{\kern0pt}}%
}%
\SNIP{SIGA-Paper-Statements:thm:c3x-hostLg-faithful+1-0}{%
\isakeywordONE{thm}\isamarkupfalse%
\ c{\isadigit{3}}x{\isacharunderscore}{\kern0pt}hostLg{\isacharunderscore}{\kern0pt}faithful%
\isanewline%
}%
\SNIP{SIGA-Paper-Statements:thm:c3x-hostLg-faithful+1-1}{%
\isa{{\isasymlbrakk}\isaconst{sri{\isacharunderscore}{\kern0pt}tab{\isacharunderscore}{\kern0pt}re}\ \isavar{slt}\ \isavar{sR}\ \isavar{E}\ \isavar{ar}\ \isavar{lv}\ \isavar{ante}\ \isavar{arC}\ \isavar{anteC}{\isacharsemicolon}{\kern0pt}\ \isaconst{c{\isadigit{3}}x{\isacharunderscore}{\kern0pt}ix}\ \isavar{slt}\ \isavar{sR}\ \isavar{E}\ \isavar{ar}\ \isavar{lv}\ \isavar{ante}\ \isavar{Mi}\ \isavar{Ar}\ \isavar{Tm}{\isasymrbrakk}\ {\isasymLongrightarrow}\ {\isacharparenleft}{\kern0pt}{\isasymemptyset}\ {\isasymturnstile}\ \isaconst{iChkD}\ {\isacharparenleft}{\kern0pt}\isaconst{drvChkIdxG}\ {\isacharparenleft}{\kern0pt}\isaconst{hostL}\ \isavar{Mi}\ \isavar{Ar}\ \isavar{Tm}\ {\isacharparenleft}{\kern0pt}\isaconst{hostLx}\ \isavar{Mi}\ {\isacharparenleft}{\kern0pt}\isaconst{chkGfixXIdx}\ {\isacharparenleft}{\kern0pt}\isaconst{miG}\ \isavar{Mi}{\isacharparenright}{\kern0pt}\ \isavar{Ar}\ {\isacharparenleft}{\kern0pt}\isaconst{wftXdIdx}\ {\isacharparenleft}{\kern0pt}\isaconst{miG}\ \isavar{Mi}{\isacharparenright}{\kern0pt}{\isacharparenright}{\kern0pt}{\isacharparenright}{\kern0pt}{\isacharparenright}{\kern0pt}{\isacharparenright}{\kern0pt}{\isacharparenright}{\kern0pt}\ {\isacharparenleft}{\kern0pt}\isactrlbold n{\isasymlbrace}\isavar{P}{\isasymrbrace}{\isacharparenright}{\kern0pt}\ {\isacharparenleft}{\kern0pt}\isactrlbold n{\isasymlbrace}\isavar{c}{\isasymrbrace}{\isacharparenright}{\kern0pt}{\isacharparenright}{\kern0pt}\ {\isacharequal}{\kern0pt}\ \isaconst{prf{\isacharunderscore}{\kern0pt}derives{\isachardot}{\kern0pt}proves}\ {\isacharparenleft}{\kern0pt}\isaconst{sri{\isacharunderscore}{\kern0pt}host{\isachardot}{\kern0pt}sri{\isacharunderscore}{\kern0pt}derives}\ \isavar{E}\ \isavar{ar}\ \isavar{ante}\ {\isacharparenleft}{\kern0pt}\isaconst{sri{\isacharunderscore}{\kern0pt}tab{\isachardot}{\kern0pt}sgf{\isacharunderscore}{\kern0pt}gfix}\ \isavar{E}\ \isavar{ar}{\isacharparenright}{\kern0pt}\ {\isacharparenleft}{\kern0pt}{\isasymlambda}{\isacharunderscore}{\kern0pt}\ {\isacharunderscore}{\kern0pt}{\isachardot}{\kern0pt}\ {\isacharbrackleft}{\kern0pt}{\isacharbrackright}{\kern0pt}{\isacharparenright}{\kern0pt}{\isacharparenright}{\kern0pt}\ \isavar{P}\ {\isasymemptyset}\ \isavar{c}}%
}%
\SNIP{SIGA-Paper-Statements:thm:c3x-hostLg-fires-iff+1-0}{%
\isakeywordONE{thm}\isamarkupfalse%
\ c{\isadigit{3}}x{\isacharunderscore}{\kern0pt}hostLg{\isacharunderscore}{\kern0pt}fires{\isacharunderscore}{\kern0pt}iff%
\isanewline%
}%
\SNIP{SIGA-Paper-Statements:thm:c3x-hostLg-fires-iff+1-1}{%
\isa{{\isasymlbrakk}\isaconst{sri{\isacharunderscore}{\kern0pt}tab{\isacharunderscore}{\kern0pt}re}\ \isavar{slt}\ \isavar{sR}\ \isavar{E}\ \isavar{ar}\ \isavar{lv}\ \isavar{ante}\ \isavar{arC}\ \isavar{anteC}{\isacharsemicolon}{\kern0pt}\ \isaconst{c{\isadigit{3}}x{\isacharunderscore}{\kern0pt}ix}\ \isavar{slt}\ \isavar{sR}\ \isavar{E}\ \isavar{ar}\ \isavar{lv}\ \isavar{ante}\ \isavar{Mi}\ \isavar{Ar}\ \isavar{Tm}{\isasymrbrakk}\ {\isasymLongrightarrow}\ {\isacharparenleft}{\kern0pt}\isaconst{pr{\isadigit{2}}fi}\ {\isacharparenleft}{\kern0pt}\isaconst{drvChkIdxG}\ {\isacharparenleft}{\kern0pt}\isaconst{hostL}\ \isavar{Mi}\ \isavar{Ar}\ \isavar{Tm}\ {\isacharparenleft}{\kern0pt}\isaconst{hostLx}\ \isavar{Mi}\ {\isacharparenleft}{\kern0pt}\isaconst{chkGfixXIdx}\ {\isacharparenleft}{\kern0pt}\isaconst{miG}\ \isavar{Mi}{\isacharparenright}{\kern0pt}\ \isavar{Ar}\ {\isacharparenleft}{\kern0pt}\isaconst{wftXdIdx}\ {\isacharparenleft}{\kern0pt}\isaconst{miG}\ \isavar{Mi}{\isacharparenright}{\kern0pt}{\isacharparenright}{\kern0pt}{\isacharparenright}{\kern0pt}{\isacharparenright}{\kern0pt}{\isacharparenright}{\kern0pt}{\isacharparenright}{\kern0pt}\ {\isasymlangle}{\isasymlbrace}\isavar{P}{\isasymrbrace}{\isacharcomma}{\kern0pt}{\isasymlbrace}\isavar{{\isasymGamma}}{\isasymrbrace}{\isasymrangle}\ {\isasymlbrace}\isavar{c}{\isasymrbrace}\ {\isasymnoteq}\ {\isadigit{0}}{\isacharparenright}{\kern0pt}\ {\isacharequal}{\kern0pt}\ \isaconst{sri{\isacharunderscore}{\kern0pt}host{\isachardot}{\kern0pt}sri{\isacharunderscore}{\kern0pt}derives}\ \isavar{E}\ \isavar{ar}\ \isavar{ante}\ {\isacharparenleft}{\kern0pt}\isaconst{sri{\isacharunderscore}{\kern0pt}tab{\isachardot}{\kern0pt}sgf{\isacharunderscore}{\kern0pt}gfix}\ \isavar{E}\ \isavar{ar}{\isacharparenright}{\kern0pt}\ {\isacharparenleft}{\kern0pt}{\isasymlambda}{\isacharunderscore}{\kern0pt}\ {\isacharunderscore}{\kern0pt}{\isachardot}{\kern0pt}\ {\isacharbrackleft}{\kern0pt}{\isacharbrackright}{\kern0pt}{\isacharparenright}{\kern0pt}\ \isavar{P}\ \isavar{{\isasymGamma}}\ \isavar{c}}%
}%
\SNIP{SIGA-Paper-Statements:thm:c3x-hostLg-LX+1-0}{%
\isakeywordONE{thm}\isamarkupfalse%
\ c{\isadigit{3}}x{\isacharunderscore}{\kern0pt}hostLg{\isacharunderscore}{\kern0pt}LX%
\isanewline%
}%
\SNIP{SIGA-Paper-Statements:thm:c3x-hostLg-LX+1-1}{%
\isa{{\isasymlbrakk}\isaconst{sri{\isacharunderscore}{\kern0pt}tab{\isacharunderscore}{\kern0pt}re}\ \isavar{slt}\ \isavar{sR}\ \isavar{E}\ \isavar{ar}\ \isavar{lv}\ \isavar{ante}\ \isavar{arC}\ \isavar{anteC}{\isacharsemicolon}{\kern0pt}\ \isaconst{c{\isadigit{3}}x{\isacharunderscore}{\kern0pt}ix}\ \isavar{slt}\ \isavar{sR}\ \isavar{E}\ \isavar{ar}\ \isavar{lv}\ \isavar{ante}\ \isavar{Mi}\ \isavar{Ar}\ \isavar{Tm}{\isasymrbrakk}\ {\isasymLongrightarrow}\ {\isacharparenleft}{\kern0pt}{\isasymexists}\isabound{F}{\isasymin}\isaconst{set}\ {\isacharparenleft}{\kern0pt}\isaconst{hostLx}\ \isavar{Mi}\ {\isacharparenleft}{\kern0pt}\isaconst{chkGfixXIdx}\ {\isacharparenleft}{\kern0pt}\isaconst{miG}\ \isavar{Mi}{\isacharparenright}{\kern0pt}\ \isavar{Ar}\ {\isacharparenleft}{\kern0pt}\isaconst{wftXdIdx}\ {\isacharparenleft}{\kern0pt}\isaconst{miG}\ \isavar{Mi}{\isacharparenright}{\kern0pt}{\isacharparenright}{\kern0pt}{\isacharparenright}{\kern0pt}{\isacharparenright}{\kern0pt}{\isachardot}{\kern0pt}\ \isaconst{pr{\isadigit{2}}fi}\ \isabound{F}\ {\isasymlangle}{\isasymlbrace}\isavar{P}{\isasymrbrace}{\isacharcomma}{\kern0pt}{\isasymlbrace}\isavar{{\isasymGamma}}{\isasymrbrace}{\isasymrangle}\ {\isasymlbrace}\isavar{c}{\isasymrbrace}\ {\isasymnoteq}\ {\isadigit{0}}{\isacharparenright}{\kern0pt}\ {\isacharequal}{\kern0pt}\ \isaconst{sri{\isacharunderscore}{\kern0pt}tab{\isacharunderscore}{\kern0pt}re{\isachardot}{\kern0pt}c{\isadigit{3}}x{\isacharunderscore}{\kern0pt}resid}\ \isavar{E}\ \isavar{ar}\ \isavar{P}\ \isavar{{\isasymGamma}}\ \isavar{c}}%
}%
\SNIP{SIGA-Paper-Statements:thm:c3x-hostLx-faithful+1-0}{%
\isakeywordONE{thm}\isamarkupfalse%
\ c{\isadigit{3}}x{\isacharunderscore}{\kern0pt}hostLx{\isacharunderscore}{\kern0pt}faithful%
\isanewline%
}%
\SNIP{SIGA-Paper-Statements:thm:c3x-hostLx-faithful+1-1}{%
\isa{{\isasymlbrakk}\isaconst{sri{\isacharunderscore}{\kern0pt}tab{\isacharunderscore}{\kern0pt}re}\ \isavar{slt}\ \isavar{sR}\ \isavar{E}\ \isavar{ar}\ \isavar{lv}\ \isavar{ante}\ \isavar{arC}\ \isavar{anteC}{\isacharsemicolon}{\kern0pt}\ \isaconst{c{\isadigit{3}}x{\isacharunderscore}{\kern0pt}ix}\ \isavar{slt}\ \isavar{sR}\ \isavar{E}\ \isavar{ar}\ \isavar{lv}\ \isavar{ante}\ \isavar{Mi}\ \isavar{Ar}\ \isavar{Tm}{\isacharsemicolon}{\kern0pt}\ {\isasymAnd}\isabound{P}\ \isabound{{\isasymGamma}}\ \isabound{c}{\isachardot}{\kern0pt}\ {\isacharparenleft}{\kern0pt}\isaconst{pr{\isadigit{2}}fi}\ \isavar{Fg}\ {\isasymlangle}{\isasymlbrace}\isabound{P}{\isasymrbrace}{\isacharcomma}{\kern0pt}{\isasymlbrace}\isabound{{\isasymGamma}}{\isasymrbrace}{\isasymrangle}\ {\isasymlbrace}\isabound{c}{\isasymrbrace}\ {\isasymnoteq}\ {\isadigit{0}}{\isacharparenright}{\kern0pt}\ {\isacharequal}{\kern0pt}\ \isaconst{sri{\isacharunderscore}{\kern0pt}tab{\isachardot}{\kern0pt}sgf{\isacharunderscore}{\kern0pt}gfix}\ \isavar{E}\ \isavar{ar}\ \isabound{P}\ \isabound{{\isasymGamma}}\ \isabound{c}{\isasymrbrakk}\ {\isasymLongrightarrow}\ {\isacharparenleft}{\kern0pt}{\isasymemptyset}\ {\isasymturnstile}\ \isaconst{iChkD}\ {\isacharparenleft}{\kern0pt}\isaconst{drvChkIdxG}\ {\isacharparenleft}{\kern0pt}\isaconst{hostL}\ \isavar{Mi}\ \isavar{Ar}\ \isavar{Tm}\ {\isacharparenleft}{\kern0pt}\isaconst{hostLx}\ \isavar{Mi}\ \isavar{Fg}{\isacharparenright}{\kern0pt}{\isacharparenright}{\kern0pt}{\isacharparenright}{\kern0pt}\ {\isacharparenleft}{\kern0pt}\isactrlbold n{\isasymlbrace}\isavar{P}{\isasymrbrace}{\isacharparenright}{\kern0pt}\ {\isacharparenleft}{\kern0pt}\isactrlbold n{\isasymlbrace}\isavar{c}{\isasymrbrace}{\isacharparenright}{\kern0pt}{\isacharparenright}{\kern0pt}\ {\isacharequal}{\kern0pt}\ \isaconst{prf{\isacharunderscore}{\kern0pt}derives{\isachardot}{\kern0pt}proves}\ {\isacharparenleft}{\kern0pt}\isaconst{sri{\isacharunderscore}{\kern0pt}host{\isachardot}{\kern0pt}sri{\isacharunderscore}{\kern0pt}derives}\ \isavar{E}\ \isavar{ar}\ \isavar{ante}\ {\isacharparenleft}{\kern0pt}\isaconst{sri{\isacharunderscore}{\kern0pt}tab{\isachardot}{\kern0pt}sgf{\isacharunderscore}{\kern0pt}gfix}\ \isavar{E}\ \isavar{ar}{\isacharparenright}{\kern0pt}\ {\isacharparenleft}{\kern0pt}{\isasymlambda}{\isacharunderscore}{\kern0pt}\ {\isacharunderscore}{\kern0pt}{\isachardot}{\kern0pt}\ {\isacharbrackleft}{\kern0pt}{\isacharbrackright}{\kern0pt}{\isacharparenright}{\kern0pt}{\isacharparenright}{\kern0pt}\ \isavar{P}\ {\isasymemptyset}\ \isavar{c}}%
}%
\SNIP{SIGA-Paper-Statements:thm:hg2-host-g2t+1-0}{%
\isakeywordONE{thm}\isamarkupfalse%
\ hg{\isadigit{2}}{\isacharunderscore}{\kern0pt}host{\isacharunderscore}{\kern0pt}g{\isadigit{2}}t%
\isanewline%
}%
\SNIP{SIGA-Paper-Statements:thm:hg2-host-g2t+1-1}{%
\isa{{\isasymlbrakk}\isaconst{sri{\isacharunderscore}{\kern0pt}tab{\isacharunderscore}{\kern0pt}re}\ \isavar{slt}\ \isavar{sR}\ \isavar{E}\ \isavar{ar}\ \isavar{lv}\ \isavar{ante}\ \isavar{arC}\ \isavar{anteC}{\isacharsemicolon}{\kern0pt}\ \isaconst{c{\isadigit{3}}x{\isacharunderscore}{\kern0pt}ix}\ \isavar{slt}\ \isavar{sR}\ \isavar{E}\ \isavar{ar}\ \isavar{lv}\ \isavar{ante}\ \isavar{Mi}\ \isavar{Ar}\ \isavar{Tm}{\isasymrbrakk}\ {\isasymLongrightarrow}\ \isaconst{g{\isadigit{2}}t}\ {\isacharparenleft}{\kern0pt}\isaconst{hostL}\ \isavar{Mi}\ \isavar{Ar}\ \isavar{Tm}\ {\isacharparenleft}{\kern0pt}\isaconst{hostLx}\ \isavar{Mi}\ {\isacharparenleft}{\kern0pt}\isaconst{chkGfixXIdx}\ {\isacharparenleft}{\kern0pt}\isaconst{miG}\ \isavar{Mi}{\isacharparenright}{\kern0pt}\ \isavar{Ar}\ {\isacharparenleft}{\kern0pt}\isaconst{wftXdIdx}\ {\isacharparenleft}{\kern0pt}\isaconst{miG}\ \isavar{Mi}{\isacharparenright}{\kern0pt}{\isacharparenright}{\kern0pt}{\isacharparenright}{\kern0pt}{\isacharparenright}{\kern0pt}{\isacharparenright}{\kern0pt}\ {\isacharparenleft}{\kern0pt}\isaconst{sri{\isacharunderscore}{\kern0pt}host{\isachardot}{\kern0pt}sri{\isacharunderscore}{\kern0pt}derives}\ \isavar{E}\ \isavar{ar}\ \isavar{ante}\ {\isacharparenleft}{\kern0pt}\isaconst{sri{\isacharunderscore}{\kern0pt}tab{\isachardot}{\kern0pt}sgf{\isacharunderscore}{\kern0pt}gfix}\ \isavar{E}\ \isavar{ar}{\isacharparenright}{\kern0pt}\ {\isacharparenleft}{\kern0pt}{\isasymlambda}{\isacharunderscore}{\kern0pt}\ {\isacharunderscore}{\kern0pt}{\isachardot}{\kern0pt}\ {\isacharbrackleft}{\kern0pt}{\isacharbrackright}{\kern0pt}{\isacharparenright}{\kern0pt}{\isacharparenright}{\kern0pt}\ {\isacharparenleft}{\kern0pt}{\isasymlambda}\isabound{{\isasymGamma}}{\isachardot}{\kern0pt}\ \isaconst{sri{\isacharunderscore}{\kern0pt}host{\isachardot}{\kern0pt}sgv{\isacharunderscore}{\kern0pt}entR}\ \isavar{E}\ \isavar{ar}\ \isavar{ante}\ {\isacharparenleft}{\kern0pt}\isaconst{sri{\isacharunderscore}{\kern0pt}tab{\isachardot}{\kern0pt}sgf{\isacharunderscore}{\kern0pt}gfix}\ \isavar{E}\ \isavar{ar}{\isacharparenright}{\kern0pt}\ {\isacharparenleft}{\kern0pt}{\isasymlambda}{\isacharunderscore}{\kern0pt}\ {\isacharunderscore}{\kern0pt}{\isachardot}{\kern0pt}\ {\isacharbrackleft}{\kern0pt}{\isacharbrackright}{\kern0pt}{\isacharparenright}{\kern0pt}\ {\isacharparenleft}{\kern0pt}\isaconst{ffilter}\ \isaconst{wft}\ \isabound{{\isasymGamma}}{\isacharparenright}{\kern0pt}{\isacharparenright}{\kern0pt}}%
}%
\SNIP{SIGA-Paper-Statements:thm:hg2-goedel2-internal-host+1-0}{%
\isakeywordONE{thm}\isamarkupfalse%
\ hg{\isadigit{2}}{\isacharunderscore}{\kern0pt}goedel{\isadigit{2}}{\isacharunderscore}{\kern0pt}internal{\isacharunderscore}{\kern0pt}host%
\isanewline%
}%
\SNIP{SIGA-Paper-Statements:thm:hg2-goedel2-internal-host+1-1}{%
\isa{{\isasymlbrakk}\isaconst{sri{\isacharunderscore}{\kern0pt}tab{\isacharunderscore}{\kern0pt}re}\ \isavar{slt}\ \isavar{sR}\ \isavar{E}\ \isavar{ar}\ \isavar{lv}\ \isavar{ante}\ \isavar{arC}\ \isavar{anteC}{\isacharsemicolon}{\kern0pt}\ \isaconst{c{\isadigit{3}}x{\isacharunderscore}{\kern0pt}ix}\ \isavar{slt}\ \isavar{sR}\ \isavar{E}\ \isavar{ar}\ \isavar{lv}\ \isavar{ante}\ \isavar{Mi}\ \isavar{Ar}\ \isavar{Tm}{\isasymrbrakk}\ {\isasymLongrightarrow}\ \isaconst{prf{\isacharunderscore}{\kern0pt}derives{\isachardot}{\kern0pt}entails}\ {\isacharparenleft}{\kern0pt}\isaconst{sri{\isacharunderscore}{\kern0pt}host{\isachardot}{\kern0pt}sri{\isacharunderscore}{\kern0pt}derives}\ \isavar{E}\ \isavar{ar}\ \isavar{ante}\ {\isacharparenleft}{\kern0pt}\isaconst{sri{\isacharunderscore}{\kern0pt}tab{\isachardot}{\kern0pt}sgf{\isacharunderscore}{\kern0pt}gfix}\ \isavar{E}\ \isavar{ar}{\isacharparenright}{\kern0pt}\ {\isacharparenleft}{\kern0pt}{\isasymlambda}{\isacharunderscore}{\kern0pt}\ {\isacharunderscore}{\kern0pt}{\isachardot}{\kern0pt}\ {\isacharbrackleft}{\kern0pt}{\isacharbrackright}{\kern0pt}{\isacharparenright}{\kern0pt}{\isacharparenright}{\kern0pt}\ {\isacharparenleft}{\kern0pt}\isactrlbold A\ \isactrlbold {\isasymcdot}\ {\isacharparenleft}{\kern0pt}\isactrlbold {\isasymlambda}{\isacharparenleft}{\kern0pt}\isactrlbold {\isasymnot}\isaconst{iChkD}\ {\isacharparenleft}{\kern0pt}\isaconst{drvChkIdxG}\ {\isacharparenleft}{\kern0pt}\isaconst{hostL}\ \isavar{Mi}\ \isavar{Ar}\ \isavar{Tm}\ {\isacharparenleft}{\kern0pt}\isaconst{hostLx}\ \isavar{Mi}\ {\isacharparenleft}{\kern0pt}\isaconst{chkGfixXIdx}\ {\isacharparenleft}{\kern0pt}\isaconst{miG}\ \isavar{Mi}{\isacharparenright}{\kern0pt}\ \isavar{Ar}\ {\isacharparenleft}{\kern0pt}\isaconst{wftXdIdx}\ {\isacharparenleft}{\kern0pt}\isaconst{miG}\ \isavar{Mi}{\isacharparenright}{\kern0pt}{\isacharparenright}{\kern0pt}{\isacharparenright}{\kern0pt}{\isacharparenright}{\kern0pt}{\isacharparenright}{\kern0pt}{\isacharparenright}{\kern0pt}\ \isactrlbold v\isactrlsub {\isadigit{0}}\ \isaconst{cEq{\isadigit{0}}{\isadigit{1}}}{\isacharparenright}{\kern0pt}{\isacharparenright}{\kern0pt}\ {\isasymtriangleright}\ {\isasymemptyset}{\isacharparenright}{\kern0pt}\ {\isacharparenleft}{\kern0pt}\isactrlbold {\isasymnot}\isactrlbold {\isasymnot}\isactrlbold A\ \isactrlbold {\isasymcdot}\ {\isacharparenleft}{\kern0pt}\isactrlbold {\isasymlambda}{\isacharparenleft}{\kern0pt}\isactrlbold {\isasymnot}\isaconst{iChkD}\ {\isacharparenleft}{\kern0pt}\isaconst{drvChkIdxG}\ {\isacharparenleft}{\kern0pt}\isaconst{hostL}\ \isavar{Mi}\ \isavar{Ar}\ \isavar{Tm}\ {\isacharparenleft}{\kern0pt}\isaconst{hostLx}\ \isavar{Mi}\ {\isacharparenleft}{\kern0pt}\isaconst{chkGfixXIdx}\ {\isacharparenleft}{\kern0pt}\isaconst{miG}\ \isavar{Mi}{\isacharparenright}{\kern0pt}\ \isavar{Ar}\ {\isacharparenleft}{\kern0pt}\isaconst{wftXdIdx}\ {\isacharparenleft}{\kern0pt}\isaconst{miG}\ \isavar{Mi}{\isacharparenright}{\kern0pt}{\isacharparenright}{\kern0pt}{\isacharparenright}{\kern0pt}{\isacharparenright}{\kern0pt}{\isacharparenright}{\kern0pt}{\isacharparenright}{\kern0pt}\ \isactrlbold v\isactrlsub {\isadigit{0}}\ {\isacharparenleft}{\kern0pt}{\isasymupharpoonleft}{\isacharparenleft}{\kern0pt}\isactrlbold n{\isasymlbrace}\isactrlbold A\ \isactrlbold {\isasymcdot}\ {\isacharparenleft}{\kern0pt}\isactrlbold {\isasymlambda}{\isacharparenleft}{\kern0pt}\isactrlbold {\isasymnot}\isaconst{iChkD}\ {\isacharparenleft}{\kern0pt}\isaconst{drvChkIdxG}\ {\isacharparenleft}{\kern0pt}\isaconst{hostL}\ \isavar{Mi}\ \isavar{Ar}\ \isavar{Tm}\ {\isacharparenleft}{\kern0pt}\isaconst{hostLx}\ \isavar{Mi}\ {\isacharparenleft}{\kern0pt}\isaconst{chkGfixXIdx}\ {\isacharparenleft}{\kern0pt}\isaconst{miG}\ \isavar{Mi}{\isacharparenright}{\kern0pt}\ \isavar{Ar}\ {\isacharparenleft}{\kern0pt}\isaconst{wftXdIdx}\ {\isacharparenleft}{\kern0pt}\isaconst{miG}\ \isavar{Mi}{\isacharparenright}{\kern0pt}{\isacharparenright}{\kern0pt}{\isacharparenright}{\kern0pt}{\isacharparenright}{\kern0pt}{\isacharparenright}{\kern0pt}{\isacharparenright}{\kern0pt}\ \isactrlbold v\isactrlsub {\isadigit{0}}\ \isaconst{cEq{\isadigit{0}}{\isadigit{1}}}{\isacharparenright}{\kern0pt}{\isacharparenright}{\kern0pt}{\isasymrbrace}{\isacharparenright}{\kern0pt}{\isacharparenright}{\kern0pt}{\isacharparenright}{\kern0pt}{\isacharparenright}{\kern0pt}{\isacharparenright}{\kern0pt}}%
}%
\SNIP{SIGA-Paper-Statements:thm:hg2-goedel2-sentence-host+1-0}{%
\isakeywordONE{thm}\isamarkupfalse%
\ hg{\isadigit{2}}{\isacharunderscore}{\kern0pt}goedel{\isadigit{2}}{\isacharunderscore}{\kern0pt}sentence{\isacharunderscore}{\kern0pt}host%
\isanewline%
}%
\SNIP{SIGA-Paper-Statements:thm:hg2-goedel2-sentence-host+1-1}{%
\isa{{\isasymlbrakk}\isaconst{sri{\isacharunderscore}{\kern0pt}tab{\isacharunderscore}{\kern0pt}re}\ \isavar{slt}\ \isavar{sR}\ \isavar{E}\ \isavar{ar}\ \isavar{lv}\ \isavar{ante}\ \isavar{arC}\ \isavar{anteC}{\isacharsemicolon}{\kern0pt}\ \isaconst{c{\isadigit{3}}x{\isacharunderscore}{\kern0pt}ix}\ \isavar{slt}\ \isavar{sR}\ \isavar{E}\ \isavar{ar}\ \isavar{lv}\ \isavar{ante}\ \isavar{Mi}\ \isavar{Ar}\ \isavar{Tm}{\isasymrbrakk}\ {\isasymLongrightarrow}\ \isaconst{prf{\isacharunderscore}{\kern0pt}derives{\isachardot}{\kern0pt}entails}\ {\isacharparenleft}{\kern0pt}\isaconst{sri{\isacharunderscore}{\kern0pt}host{\isachardot}{\kern0pt}sri{\isacharunderscore}{\kern0pt}derives}\ \isavar{E}\ \isavar{ar}\ \isavar{ante}\ {\isacharparenleft}{\kern0pt}\isaconst{sri{\isacharunderscore}{\kern0pt}tab{\isachardot}{\kern0pt}sgf{\isacharunderscore}{\kern0pt}gfix}\ \isavar{E}\ \isavar{ar}{\isacharparenright}{\kern0pt}\ {\isacharparenleft}{\kern0pt}{\isasymlambda}{\isacharunderscore}{\kern0pt}\ {\isacharunderscore}{\kern0pt}{\isachardot}{\kern0pt}\ {\isacharbrackleft}{\kern0pt}{\isacharbrackright}{\kern0pt}{\isacharparenright}{\kern0pt}{\isacharparenright}{\kern0pt}\ {\isasymemptyset}\ {\isacharparenleft}{\kern0pt}\isactrlbold A\ \isactrlbold {\isasymcdot}\ {\isacharparenleft}{\kern0pt}\isactrlbold {\isasymlambda}{\isacharparenleft}{\kern0pt}\isaconst{iChkD}\ {\isacharparenleft}{\kern0pt}\isaconst{drvChkIdxG}\ {\isacharparenleft}{\kern0pt}\isaconst{hostL}\ \isavar{Mi}\ \isavar{Ar}\ \isavar{Tm}\ {\isacharparenleft}{\kern0pt}\isaconst{hostLx}\ \isavar{Mi}\ {\isacharparenleft}{\kern0pt}\isaconst{chkGfixXIdx}\ {\isacharparenleft}{\kern0pt}\isaconst{miG}\ \isavar{Mi}{\isacharparenright}{\kern0pt}\ \isavar{Ar}\ {\isacharparenleft}{\kern0pt}\isaconst{wftXdIdx}\ {\isacharparenleft}{\kern0pt}\isaconst{miG}\ \isavar{Mi}{\isacharparenright}{\kern0pt}{\isacharparenright}{\kern0pt}{\isacharparenright}{\kern0pt}{\isacharparenright}{\kern0pt}{\isacharparenright}{\kern0pt}{\isacharparenright}{\kern0pt}\ \isactrlbold v\isactrlsub {\isadigit{0}}\ {\isacharparenleft}{\kern0pt}\isactrlbold n{\isasymlbrace}\isactrlbold A\ \isactrlbold {\isasymcdot}\ {\isacharparenleft}{\kern0pt}\isactrlbold {\isasymlambda}{\isacharparenleft}{\kern0pt}\isactrlbold {\isasymnot}\isaconst{iChkD}\ {\isacharparenleft}{\kern0pt}\isaconst{drvChkIdxG}\ {\isacharparenleft}{\kern0pt}\isaconst{hostL}\ \isavar{Mi}\ \isavar{Ar}\ \isavar{Tm}\ {\isacharparenleft}{\kern0pt}\isaconst{hostLx}\ \isavar{Mi}\ {\isacharparenleft}{\kern0pt}\isaconst{chkGfixXIdx}\ {\isacharparenleft}{\kern0pt}\isaconst{miG}\ \isavar{Mi}{\isacharparenright}{\kern0pt}\ \isavar{Ar}\ {\isacharparenleft}{\kern0pt}\isaconst{wftXdIdx}\ {\isacharparenleft}{\kern0pt}\isaconst{miG}\ \isavar{Mi}{\isacharparenright}{\kern0pt}{\isacharparenright}{\kern0pt}{\isacharparenright}{\kern0pt}{\isacharparenright}{\kern0pt}{\isacharparenright}{\kern0pt}{\isacharparenright}{\kern0pt}\ \isactrlbold v\isactrlsub {\isadigit{0}}\ \isaconst{cEq{\isadigit{0}}{\isadigit{1}}}{\isacharparenright}{\kern0pt}{\isacharparenright}{\kern0pt}{\isasymrbrace}{\isacharparenright}{\kern0pt}\ \isactrlbold {\isasymlongrightarrow}\ \isactrlbold {\isasymnot}\isactrlbold A\ \isactrlbold {\isasymcdot}\ {\isacharparenleft}{\kern0pt}\isactrlbold {\isasymlambda}{\isacharparenleft}{\kern0pt}\isactrlbold {\isasymnot}\isaconst{iChkD}\ {\isacharparenleft}{\kern0pt}\isaconst{drvChkIdxG}\ {\isacharparenleft}{\kern0pt}\isaconst{hostL}\ \isavar{Mi}\ \isavar{Ar}\ \isavar{Tm}\ {\isacharparenleft}{\kern0pt}\isaconst{hostLx}\ \isavar{Mi}\ {\isacharparenleft}{\kern0pt}\isaconst{chkGfixXIdx}\ {\isacharparenleft}{\kern0pt}\isaconst{miG}\ \isavar{Mi}{\isacharparenright}{\kern0pt}\ \isavar{Ar}\ {\isacharparenleft}{\kern0pt}\isaconst{wftXdIdx}\ {\isacharparenleft}{\kern0pt}\isaconst{miG}\ \isavar{Mi}{\isacharparenright}{\kern0pt}{\isacharparenright}{\kern0pt}{\isacharparenright}{\kern0pt}{\isacharparenright}{\kern0pt}{\isacharparenright}{\kern0pt}{\isacharparenright}{\kern0pt}\ \isactrlbold v\isactrlsub {\isadigit{0}}\ \isaconst{cEq{\isadigit{0}}{\isadigit{1}}}{\isacharparenright}{\kern0pt}{\isacharparenright}{\kern0pt}{\isacharparenright}{\kern0pt}{\isacharparenright}{\kern0pt}{\isacharparenright}{\kern0pt}}%
}%
\SNIP{SIGA-Paper-Statements:thm:lvn-hostLGB-fires-iff+1-0}{%
\isakeywordONE{thm}\isamarkupfalse%
\ lvn{\isacharunderscore}{\kern0pt}hostLGB{\isacharunderscore}{\kern0pt}fires{\isacharunderscore}{\kern0pt}iff%
\isanewline%
}%
\SNIP{SIGA-Paper-Statements:thm:lvn-hostLGB-fires-iff+1-1}{%
\isa{{\isasymlbrakk}\isaconst{sri{\isacharunderscore}{\kern0pt}tab{\isacharunderscore}{\kern0pt}re}\ \isavar{slt}\ \isavar{sR}\ \isavar{E}\ \isavar{ar}\ \isavar{lv}\ \isavar{ante}\ \isavar{arC}\ \isavar{anteC}{\isacharsemicolon}{\kern0pt}\ \isaconst{c{\isadigit{3}}x{\isacharunderscore}{\kern0pt}ix}\ \isavar{slt}\ \isavar{sR}\ \isavar{E}\ \isavar{ar}\ \isavar{lv}\ \isavar{ante}\ \isavar{Mi}\ \isavar{Ar}\ \isavar{Tm}{\isacharsemicolon}{\kern0pt}\ \isavar{E}\ {\isasymsubseteq}\ {\isacharbraceleft}{\kern0pt}{\isadigit{1}}{\isadigit{0}}{\isacharcomma}{\kern0pt}\ {\isadigit{1}}{\isadigit{1}}{\isacharbraceright}{\kern0pt}{\isacharsemicolon}{\kern0pt}\ {\isasymAnd}\isabound{k}{\isachardot}{\kern0pt}\ \isabound{k}\ {\isasymin}\ \isavar{E}\ {\isasymLongrightarrow}\ {\isadigit{0}}\ {\isacharless}{\kern0pt}\ \isavar{ar}\ \isabound{k}{\isasymrbrakk}\ {\isasymLongrightarrow}\ {\isacharparenleft}{\kern0pt}\isaconst{pr{\isadigit{2}}fi}\ {\isacharparenleft}{\kern0pt}\isaconst{drvChkIdxG}\ {\isacharparenleft}{\kern0pt}\isaconst{hostLG}\ \isavar{Mi}\ \isavar{Ar}\ \isavar{Tm}\ {\isacharparenleft}{\kern0pt}\isaconst{hostLx}\ \isavar{Mi}\ {\isacharparenleft}{\kern0pt}\isaconst{chkGfixXIdx}\ {\isacharparenleft}{\kern0pt}\isaconst{miG}\ \isavar{Mi}{\isacharparenright}{\kern0pt}\ \isavar{Ar}\ {\isacharparenleft}{\kern0pt}\isaconst{wftXdIdx}\ {\isacharparenleft}{\kern0pt}\isaconst{miG}\ \isavar{Mi}{\isacharparenright}{\kern0pt}{\isacharparenright}{\kern0pt}{\isacharparenright}{\kern0pt}{\isacharparenright}{\kern0pt}\ {\isacharparenleft}{\kern0pt}\isaconst{chkSriIBIdx}\ \isavar{Mi}\ \isavar{Ar}\ \isavar{Tm}\ \isavar{a}{\isacharparenright}{\kern0pt}{\isacharparenright}{\kern0pt}{\isacharparenright}{\kern0pt}\ {\isasymlangle}{\isasymlbrace}\isavar{P}{\isasymrbrace}{\isacharcomma}{\kern0pt}{\isasymlbrace}\isavar{{\isasymGamma}}{\isasymrbrace}{\isasymrangle}\ {\isasymlbrace}\isavar{c}{\isasymrbrace}\ {\isasymnoteq}\ {\isadigit{0}}{\isacharparenright}{\kern0pt}\ {\isacharequal}{\kern0pt}\ \isaconst{sri{\isacharunderscore}{\kern0pt}host{\isachardot}{\kern0pt}sri{\isacharunderscore}{\kern0pt}derives}\ \isavar{E}\ \isavar{ar}\ \isavar{ante}\ {\isacharparenleft}{\kern0pt}\isaconst{sri{\isacharunderscore}{\kern0pt}tab{\isachardot}{\kern0pt}sgf{\isacharunderscore}{\kern0pt}gfix}\ \isavar{E}\ \isavar{ar}{\isacharparenright}{\kern0pt}\ {\isacharparenleft}{\kern0pt}\isaconst{lvnB}\ \isavar{a}{\isacharparenright}{\kern0pt}\ \isavar{P}\ \isavar{{\isasymGamma}}\ \isavar{c}}%
}%
\SNIP{SIGA-Paper-Statements:thm:lvn-goedel2-hostB+1-0}{%
\isakeywordONE{thm}\isamarkupfalse%
\ lvn{\isacharunderscore}{\kern0pt}goedel{\isadigit{2}}{\isacharunderscore}{\kern0pt}hostB%
\isanewline%
}%
\SNIP{SIGA-Paper-Statements:thm:lvn-goedel2-hostB+1-1}{%
\isa{{\isasymlbrakk}\isaconst{sri{\isacharunderscore}{\kern0pt}tab{\isacharunderscore}{\kern0pt}re}\ \isavar{slt}\ \isavar{sR}\ \isavar{E}\ \isavar{ar}\ \isavar{lv}\ \isavar{ante}\ \isavar{arC}\ \isavar{anteC}{\isacharsemicolon}{\kern0pt}\ \isaconst{c{\isadigit{3}}x{\isacharunderscore}{\kern0pt}ix}\ \isavar{slt}\ \isavar{sR}\ \isavar{E}\ \isavar{ar}\ \isavar{lv}\ \isavar{ante}\ \isavar{Mi}\ \isavar{Ar}\ \isavar{Tm}{\isacharsemicolon}{\kern0pt}\ \isavar{E}\ {\isasymsubseteq}\ {\isacharbraceleft}{\kern0pt}{\isadigit{1}}{\isadigit{0}}{\isacharcomma}{\kern0pt}\ {\isadigit{1}}{\isadigit{1}}{\isacharbraceright}{\kern0pt}{\isacharsemicolon}{\kern0pt}\ {\isasymAnd}\isabound{k}{\isachardot}{\kern0pt}\ \isabound{k}\ {\isasymin}\ \isavar{E}\ {\isasymLongrightarrow}\ {\isadigit{0}}\ {\isacharless}{\kern0pt}\ \isavar{ar}\ \isabound{k}{\isacharsemicolon}{\kern0pt}\ {\isasymnot}\ \isaconst{prf{\isacharunderscore}{\kern0pt}derives{\isachardot}{\kern0pt}entails}\ {\isacharparenleft}{\kern0pt}\isaconst{sri{\isacharunderscore}{\kern0pt}host{\isachardot}{\kern0pt}sri{\isacharunderscore}{\kern0pt}derives}\ \isavar{E}\ \isavar{ar}\ \isavar{ante}\ {\isacharparenleft}{\kern0pt}\isaconst{sri{\isacharunderscore}{\kern0pt}tab{\isachardot}{\kern0pt}sgf{\isacharunderscore}{\kern0pt}gfix}\ \isavar{E}\ \isavar{ar}{\isacharparenright}{\kern0pt}\ {\isacharparenleft}{\kern0pt}\isaconst{lvnB}\ \isavar{a}{\isacharparenright}{\kern0pt}{\isacharparenright}{\kern0pt}\ {\isasymemptyset}\ {\isacharparenleft}{\kern0pt}\isactrlbold {\isadigit{0}}\ \isactrlbold {\isacharequal}{\kern0pt}\ \isactrlbold n{\isadigit{1}}{\isacharparenright}{\kern0pt}{\isasymrbrakk}\ {\isasymLongrightarrow}\ {\isasymnot}\ \isaconst{prf{\isacharunderscore}{\kern0pt}derives{\isachardot}{\kern0pt}entails}\ {\isacharparenleft}{\kern0pt}\isaconst{sri{\isacharunderscore}{\kern0pt}host{\isachardot}{\kern0pt}sri{\isacharunderscore}{\kern0pt}derives}\ \isavar{E}\ \isavar{ar}\ \isavar{ante}\ {\isacharparenleft}{\kern0pt}\isaconst{sri{\isacharunderscore}{\kern0pt}tab{\isachardot}{\kern0pt}sgf{\isacharunderscore}{\kern0pt}gfix}\ \isavar{E}\ \isavar{ar}{\isacharparenright}{\kern0pt}\ {\isacharparenleft}{\kern0pt}\isaconst{lvnB}\ \isavar{a}{\isacharparenright}{\kern0pt}{\isacharparenright}{\kern0pt}\ {\isasymemptyset}\ {\isacharparenleft}{\kern0pt}\isactrlbold A\ \isactrlbold {\isasymcdot}\ {\isacharparenleft}{\kern0pt}\isactrlbold {\isasymlambda}{\isacharparenleft}{\kern0pt}\isactrlbold {\isasymnot}\isaconst{iChkD}\ {\isacharparenleft}{\kern0pt}\isaconst{drvChkIdxG}\ {\isacharparenleft}{\kern0pt}\isaconst{hostLG}\ \isavar{Mi}\ \isavar{Ar}\ \isavar{Tm}\ {\isacharparenleft}{\kern0pt}\isaconst{hostLx}\ \isavar{Mi}\ {\isacharparenleft}{\kern0pt}\isaconst{chkGfixXIdx}\ {\isacharparenleft}{\kern0pt}\isaconst{miG}\ \isavar{Mi}{\isacharparenright}{\kern0pt}\ \isavar{Ar}\ {\isacharparenleft}{\kern0pt}\isaconst{wftXdIdx}\ {\isacharparenleft}{\kern0pt}\isaconst{miG}\ \isavar{Mi}{\isacharparenright}{\kern0pt}{\isacharparenright}{\kern0pt}{\isacharparenright}{\kern0pt}{\isacharparenright}{\kern0pt}\ {\isacharparenleft}{\kern0pt}\isaconst{chkSriIBIdx}\ \isavar{Mi}\ \isavar{Ar}\ \isavar{Tm}\ \isavar{a}{\isacharparenright}{\kern0pt}{\isacharparenright}{\kern0pt}{\isacharparenright}{\kern0pt}\ \isactrlbold v\isactrlsub {\isadigit{0}}\ \isaconst{cEq{\isadigit{0}}{\isadigit{1}}}{\isacharparenright}{\kern0pt}{\isacharparenright}{\kern0pt}{\isacharparenright}{\kern0pt}}%
}%
\SNIP{SIGA-Paper-Statements:thm:c3x-hostLG-iff-bnd+1-0}{%
\isakeywordONE{thm}\isamarkupfalse%
\ c{\isadigit{3}}x{\isacharunderscore}{\kern0pt}hostLG{\isacharunderscore}{\kern0pt}iff{\isacharunderscore}{\kern0pt}bnd%
\isanewline%
}%
\SNIP{SIGA-Paper-Statements:thm:c3x-hostLG-iff-bnd+1-1}{%
\isa{{\isasymlbrakk}\isaconst{sri{\isacharunderscore}{\kern0pt}tab{\isacharunderscore}{\kern0pt}re}\ \isavar{slt}\ \isavar{sR}\ \isavar{E}\ \isavar{ar}\ \isavar{lv}\ \isavar{ante}\ \isavar{arC}\ \isavar{anteC}{\isacharsemicolon}{\kern0pt}\ \isaconst{c{\isadigit{3}}x{\isacharunderscore}{\kern0pt}ix}\ \isavar{slt}\ \isavar{sR}\ \isavar{E}\ \isavar{ar}\ \isavar{lv}\ \isavar{ante}\ \isavar{Mi}\ \isavar{Ar}\ \isavar{Tm}{\isacharsemicolon}{\kern0pt}\ {\isasymAnd}\isabound{P}\ \isabound{{\isasymGamma}}\ \isabound{c}{\isachardot}{\kern0pt}\ {\isacharparenleft}{\kern0pt}{\isasymexists}\isabound{F}{\isasymin}\isaconst{set}\ \isavar{Lx}{\isachardot}{\kern0pt}\ \isaconst{pr{\isadigit{2}}fi}\ \isabound{F}\ {\isasymlangle}{\isasymlbrace}\isabound{P}{\isasymrbrace}{\isacharcomma}{\kern0pt}{\isasymlbrace}\isabound{{\isasymGamma}}{\isasymrbrace}{\isasymrangle}\ {\isasymlbrace}\isabound{c}{\isasymrbrace}\ {\isasymnoteq}\ {\isadigit{0}}{\isacharparenright}{\kern0pt}\ {\isacharequal}{\kern0pt}\ \isaconst{sri{\isacharunderscore}{\kern0pt}tab{\isacharunderscore}{\kern0pt}re{\isachardot}{\kern0pt}c{\isadigit{3}}x{\isacharunderscore}{\kern0pt}resid}\ \isavar{E}\ \isavar{ar}\ \isabound{P}\ \isabound{{\isasymGamma}}\ \isabound{c}{\isacharsemicolon}{\kern0pt}\ {\isasymAnd}\isabound{P}\ \isabound{{\isasymGamma}}\ \isabound{c}{\isachardot}{\kern0pt}\ {\isacharparenleft}{\kern0pt}\isaconst{pr{\isadigit{2}}fi}\ \isavar{I}\ {\isasymlangle}{\isasymlbrace}\isabound{P}{\isasymrbrace}{\isacharcomma}{\kern0pt}{\isasymlbrace}\isabound{{\isasymGamma}}{\isasymrbrace}{\isasymrangle}\ {\isasymlbrace}\isabound{c}{\isasymrbrace}\ {\isasymnoteq}\ {\isadigit{0}}{\isacharparenright}{\kern0pt}\ {\isacharequal}{\kern0pt}\ \isaconst{sri{\isacharunderscore}{\kern0pt}tab{\isachardot}{\kern0pt}sri{\isacharunderscore}{\kern0pt}IB}\ \isavar{E}\ \isavar{ar}\ \isavar{ante}\ \isavar{bnd}\ \isabound{P}\ \isabound{{\isasymGamma}}\ \isabound{c}{\isasymrbrakk}\ {\isasymLongrightarrow}\ {\isacharparenleft}{\kern0pt}\isaconst{pr{\isadigit{2}}fi}\ {\isacharparenleft}{\kern0pt}\isaconst{drvChkIdxG}\ {\isacharparenleft}{\kern0pt}\isaconst{hostLG}\ \isavar{Mi}\ \isavar{Ar}\ \isavar{Tm}\ \isavar{Lx}\ \isavar{I}{\isacharparenright}{\kern0pt}{\isacharparenright}{\kern0pt}\ {\isasymlangle}{\isasymlbrace}\isavar{P}{\isasymrbrace}{\isacharcomma}{\kern0pt}{\isasymlbrace}\isavar{{\isasymGamma}}{\isasymrbrace}{\isasymrangle}\ {\isasymlbrace}\isavar{c}{\isasymrbrace}\ {\isasymnoteq}\ {\isadigit{0}}{\isacharparenright}{\kern0pt}\ {\isacharequal}{\kern0pt}\ \isaconst{sri{\isacharunderscore}{\kern0pt}host{\isachardot}{\kern0pt}sri{\isacharunderscore}{\kern0pt}derives}\ \isavar{E}\ \isavar{ar}\ \isavar{ante}\ {\isacharparenleft}{\kern0pt}\isaconst{sri{\isacharunderscore}{\kern0pt}tab{\isachardot}{\kern0pt}sgf{\isacharunderscore}{\kern0pt}gfix}\ \isavar{E}\ \isavar{ar}{\isacharparenright}{\kern0pt}\ \isavar{bnd}\ \isavar{P}\ \isavar{{\isasymGamma}}\ \isavar{c}}%
}%
\SNIP{SIGA-Paper-Statements:thm:c3x-hostLx-fires-iff+1-0}{%
\isakeywordONE{thm}\isamarkupfalse%
\ c{\isadigit{3}}x{\isacharunderscore}{\kern0pt}hostLx{\isacharunderscore}{\kern0pt}fires{\isacharunderscore}{\kern0pt}iff%
\isanewline%
}%
\SNIP{SIGA-Paper-Statements:thm:c3x-hostLx-fires-iff+1-1}{%
\isa{{\isasymlbrakk}\isaconst{sri{\isacharunderscore}{\kern0pt}tab{\isacharunderscore}{\kern0pt}re}\ \isavar{slt}\ \isavar{sR}\ \isavar{E}\ \isavar{ar}\ \isavar{lv}\ \isavar{ante}\ \isavar{arC}\ \isavar{anteC}{\isacharsemicolon}{\kern0pt}\ \isaconst{c{\isadigit{3}}x{\isacharunderscore}{\kern0pt}ix}\ \isavar{slt}\ \isavar{sR}\ \isavar{E}\ \isavar{ar}\ \isavar{lv}\ \isavar{ante}\ \isavar{Mi}\ \isavar{Ar}\ \isavar{Tm}{\isacharsemicolon}{\kern0pt}\ {\isasymAnd}\isabound{P}\ \isabound{{\isasymGamma}}\ \isabound{c}{\isachardot}{\kern0pt}\ {\isacharparenleft}{\kern0pt}\isaconst{pr{\isadigit{2}}fi}\ \isavar{Fg}\ {\isasymlangle}{\isasymlbrace}\isabound{P}{\isasymrbrace}{\isacharcomma}{\kern0pt}{\isasymlbrace}\isabound{{\isasymGamma}}{\isasymrbrace}{\isasymrangle}\ {\isasymlbrace}\isabound{c}{\isasymrbrace}\ {\isasymnoteq}\ {\isadigit{0}}{\isacharparenright}{\kern0pt}\ {\isacharequal}{\kern0pt}\ \isaconst{sri{\isacharunderscore}{\kern0pt}tab{\isachardot}{\kern0pt}sgf{\isacharunderscore}{\kern0pt}gfix}\ \isavar{E}\ \isavar{ar}\ \isabound{P}\ \isabound{{\isasymGamma}}\ \isabound{c}{\isasymrbrakk}\ {\isasymLongrightarrow}\ {\isacharparenleft}{\kern0pt}\isaconst{pr{\isadigit{2}}fi}\ {\isacharparenleft}{\kern0pt}\isaconst{drvChkIdxG}\ {\isacharparenleft}{\kern0pt}\isaconst{hostL}\ \isavar{Mi}\ \isavar{Ar}\ \isavar{Tm}\ {\isacharparenleft}{\kern0pt}\isaconst{hostLx}\ \isavar{Mi}\ \isavar{Fg}{\isacharparenright}{\kern0pt}{\isacharparenright}{\kern0pt}{\isacharparenright}{\kern0pt}\ {\isasymlangle}{\isasymlbrace}\isavar{P}{\isasymrbrace}{\isacharcomma}{\kern0pt}{\isasymlbrace}\isavar{{\isasymGamma}}{\isasymrbrace}{\isasymrangle}\ {\isasymlbrace}\isavar{c}{\isasymrbrace}\ {\isasymnoteq}\ {\isadigit{0}}{\isacharparenright}{\kern0pt}\ {\isacharequal}{\kern0pt}\ \isaconst{sri{\isacharunderscore}{\kern0pt}host{\isachardot}{\kern0pt}sri{\isacharunderscore}{\kern0pt}derives}\ \isavar{E}\ \isavar{ar}\ \isavar{ante}\ {\isacharparenleft}{\kern0pt}\isaconst{sri{\isacharunderscore}{\kern0pt}tab{\isachardot}{\kern0pt}sgf{\isacharunderscore}{\kern0pt}gfix}\ \isavar{E}\ \isavar{ar}{\isacharparenright}{\kern0pt}\ {\isacharparenleft}{\kern0pt}{\isasymlambda}{\isacharunderscore}{\kern0pt}\ {\isacharunderscore}{\kern0pt}{\isachardot}{\kern0pt}\ {\isacharbrackleft}{\kern0pt}{\isacharbrackright}{\kern0pt}{\isacharparenright}{\kern0pt}\ \isavar{P}\ \isavar{{\isasymGamma}}\ \isavar{c}}%
}%
\SNIP{SIGA-Paper-Statements:context:sri-tab+10-0}{%
\isakeywordONE{context}\isamarkupfalse%
\ sri{\isacharunderscore}{\kern0pt}tab%
}%
\SNIP{SIGA-Paper-Statements:thm:sgm-pos-iff+1-0}{%
\isakeywordONE{thm}\isamarkupfalse%
\ sgm{\isacharunderscore}{\kern0pt}pos{\isacharunderscore}{\kern0pt}iff%
\isanewline%
}%
\SNIP{SIGA-Paper-Statements:thm:sgm-pos-iff+1-1}{%
\isa{\isaconst{sri{\isacharunderscore}{\kern0pt}tab}\ \isavar{slt}\ \isavar{sR}\ \isavar{E}\ \isavar{ar}\ \isavar{lv}\ \isavar{ante}\ {\isasymLongrightarrow}\ \isaconst{sri{\isacharunderscore}{\kern0pt}tab{\isachardot}{\kern0pt}sgf{\isacharunderscore}{\kern0pt}pos}\ \isavar{E}\ \isavar{ar}\ \isavar{k}\ \isavar{t}\ {\isacharequal}{\kern0pt}\ {\isacharparenleft}{\kern0pt}{\isasymnot}\ \isaconst{free}\ \isavar{k}\ \isavar{t}\ {\isasymor}\ {\isacharparenleft}{\kern0pt}{\isasymexists}\isabound{a}\ \isabound{b}{\isachardot}{\kern0pt}\ \isavar{t}\ {\isacharequal}{\kern0pt}\ \isabound{a}\ \isactrlbold {\isasymor}\ \isabound{b}\ {\isasymand}\ \isaconst{sri{\isacharunderscore}{\kern0pt}tab{\isachardot}{\kern0pt}sgf{\isacharunderscore}{\kern0pt}pos}\ \isavar{E}\ \isavar{ar}\ \isavar{k}\ \isabound{a}\ {\isasymand}\ \isaconst{sri{\isacharunderscore}{\kern0pt}tab{\isachardot}{\kern0pt}sgf{\isacharunderscore}{\kern0pt}pos}\ \isavar{E}\ \isavar{ar}\ \isavar{k}\ \isabound{b}{\isacharparenright}{\kern0pt}\ {\isasymor}\ {\isacharparenleft}{\kern0pt}{\isasymexists}\isabound{a}{\isachardot}{\kern0pt}\ \isavar{t}\ {\isacharequal}{\kern0pt}\ \isactrlbold {\isasymnot}\isabound{a}\ {\isasymand}\ \isaconst{sri{\isacharunderscore}{\kern0pt}tab{\isachardot}{\kern0pt}sgf{\isacharunderscore}{\kern0pt}neg}\ \isavar{E}\ \isavar{ar}\ \isavar{k}\ \isabound{a}{\isacharparenright}{\kern0pt}\ {\isasymor}\ {\isacharparenleft}{\kern0pt}{\isasymexists}\isabound{u}{\isachardot}{\kern0pt}\ \isavar{t}\ {\isacharequal}{\kern0pt}\ \isaconst{trmVar}\ \isavar{k}\ \isactrlbold {\isasymcdot}\ \isabound{u}\ {\isasymand}\ \isaconst{sgf{\isacharunderscore}{\kern0pt}slot}\ \isavar{k}\ \isabound{u}{\isacharparenright}{\kern0pt}\ {\isasymor}\ {\isacharparenleft}{\kern0pt}{\isasymexists}\isabound{b}{\isachardot}{\kern0pt}\ \isavar{t}\ {\isacharequal}{\kern0pt}\ \isactrlbold A\ \isactrlbold {\isasymcdot}\ {\isacharparenleft}{\kern0pt}\isactrlbold {\isasymlambda}\isabound{b}{\isacharparenright}{\kern0pt}\ {\isasymand}\ \isaconst{sri{\isacharunderscore}{\kern0pt}tab{\isachardot}{\kern0pt}sgf{\isacharunderscore}{\kern0pt}pos}\ \isavar{E}\ \isavar{ar}\ {\isacharparenleft}{\kern0pt}\isaconst{Suc}\ \isavar{k}{\isacharparenright}{\kern0pt}\ \isabound{b}{\isacharparenright}{\kern0pt}\ {\isasymor}\ {\isacharparenleft}{\kern0pt}{\isasymexists}\isabound{k{\isadigit{0}}}\ \isabound{ts}\ \isabound{b}{\isachardot}{\kern0pt}\ \isavar{t}\ {\isacharequal}{\kern0pt}\ \isaconst{sri{\isacharunderscore}{\kern0pt}F}\ \isabound{k{\isadigit{0}}}\ \isabound{ts}\ \isabound{b}\ {\isasymand}\ \isabound{k{\isadigit{0}}}\ {\isasymin}\ \isavar{E}\ {\isasymand}\ \isaconst{length}\ \isabound{ts}\ {\isacharequal}{\kern0pt}\ \isavar{ar}\ \isabound{k{\isadigit{0}}}\ {\isasymand}\ {\isacharparenleft}{\kern0pt}{\isasymforall}\isabound{u}{\isasymin}\isaconst{set}\ \isabound{ts}{\isachardot}{\kern0pt}\ \isaconst{sgf{\isacharunderscore}{\kern0pt}slot}\ \isavar{k}\ \isabound{u}{\isacharparenright}{\kern0pt}\ {\isasymand}\ \isaconst{sri{\isacharunderscore}{\kern0pt}tab{\isachardot}{\kern0pt}sgf{\isacharunderscore}{\kern0pt}pos}\ \isavar{E}\ \isavar{ar}\ \isavar{k}\ \isabound{b}{\isacharparenright}{\kern0pt}{\isacharparenright}{\kern0pt}}%
}%
\SNIP{SIGA-Paper-Statements:thm:sgm-neg-iff+1-0}{%
\isakeywordONE{thm}\isamarkupfalse%
\ sgm{\isacharunderscore}{\kern0pt}neg{\isacharunderscore}{\kern0pt}iff%
\isanewline%
}%
\SNIP{SIGA-Paper-Statements:thm:sgm-neg-iff+1-1}{%
\isa{\isaconst{sri{\isacharunderscore}{\kern0pt}tab}\ \isavar{slt}\ \isavar{sR}\ \isavar{E}\ \isavar{ar}\ \isavar{lv}\ \isavar{ante}\ {\isasymLongrightarrow}\ \isaconst{sri{\isacharunderscore}{\kern0pt}tab{\isachardot}{\kern0pt}sgf{\isacharunderscore}{\kern0pt}neg}\ \isavar{E}\ \isavar{ar}\ \isavar{k}\ \isavar{t}\ {\isacharequal}{\kern0pt}\ {\isacharparenleft}{\kern0pt}{\isasymnot}\ \isaconst{free}\ \isavar{k}\ \isavar{t}\ {\isasymor}\ {\isacharparenleft}{\kern0pt}{\isasymexists}\isabound{a}\ \isabound{b}{\isachardot}{\kern0pt}\ \isavar{t}\ {\isacharequal}{\kern0pt}\ \isabound{a}\ \isactrlbold {\isasymor}\ \isabound{b}\ {\isasymand}\ \isaconst{sri{\isacharunderscore}{\kern0pt}tab{\isachardot}{\kern0pt}sgf{\isacharunderscore}{\kern0pt}neg}\ \isavar{E}\ \isavar{ar}\ \isavar{k}\ \isabound{a}\ {\isasymand}\ \isaconst{sri{\isacharunderscore}{\kern0pt}tab{\isachardot}{\kern0pt}sgf{\isacharunderscore}{\kern0pt}neg}\ \isavar{E}\ \isavar{ar}\ \isavar{k}\ \isabound{b}{\isacharparenright}{\kern0pt}\ {\isasymor}\ {\isacharparenleft}{\kern0pt}{\isasymexists}\isabound{a}{\isachardot}{\kern0pt}\ \isavar{t}\ {\isacharequal}{\kern0pt}\ \isactrlbold {\isasymnot}\isabound{a}\ {\isasymand}\ \isaconst{sri{\isacharunderscore}{\kern0pt}tab{\isachardot}{\kern0pt}sgf{\isacharunderscore}{\kern0pt}pos}\ \isavar{E}\ \isavar{ar}\ \isavar{k}\ \isabound{a}{\isacharparenright}{\kern0pt}\ {\isasymor}\ {\isacharparenleft}{\kern0pt}{\isasymexists}\isabound{b}{\isachardot}{\kern0pt}\ \isavar{t}\ {\isacharequal}{\kern0pt}\ \isactrlbold A\ \isactrlbold {\isasymcdot}\ {\isacharparenleft}{\kern0pt}\isactrlbold {\isasymlambda}\isabound{b}{\isacharparenright}{\kern0pt}\ {\isasymand}\ \isaconst{sri{\isacharunderscore}{\kern0pt}tab{\isachardot}{\kern0pt}sgf{\isacharunderscore}{\kern0pt}neg}\ \isavar{E}\ \isavar{ar}\ {\isacharparenleft}{\kern0pt}\isaconst{Suc}\ \isavar{k}{\isacharparenright}{\kern0pt}\ \isabound{b}{\isacharparenright}{\kern0pt}{\isacharparenright}{\kern0pt}}%
}%
\SNIP{SIGA-Paper-Statements:context:sri-tab-rev+3-0}{%
\isakeywordONE{context}\isamarkupfalse%
\ sri{\isacharunderscore}{\kern0pt}tab{\isacharunderscore}{\kern0pt}rev%
}%
\SNIP{SIGA-Paper-Statements:thm:sgm-gfix-sound+1-0}{%
\isakeywordONE{thm}\isamarkupfalse%
\ sgm{\isacharunderscore}{\kern0pt}gfix{\isacharunderscore}{\kern0pt}sound%
\isanewline%
}%
\SNIP{SIGA-Paper-Statements:thm:sgm-gfix-sound+1-1}{%
\isa{\isaconst{sri{\isacharunderscore}{\kern0pt}tab{\isacharunderscore}{\kern0pt}rev}\ \isavar{slt}\ \isavar{sR}\ \isavar{E}\ \isavar{ar}\ \isavar{lv}\ \isavar{ante}\ \isavar{arC}\ \isavar{anteC}\ {\isasymLongrightarrow}\ \isaconst{sri{\isacharunderscore}{\kern0pt}sound}\ \isavar{slt}\ \isavar{sR}\ \isavar{E}\ \isavar{ar}\ \isavar{lv}\ \isavar{ante}\ {\isacharparenleft}{\kern0pt}\isaconst{sri{\isacharunderscore}{\kern0pt}tab{\isachardot}{\kern0pt}sgf{\isacharunderscore}{\kern0pt}gfix}\ \isavar{E}\ \isavar{ar}{\isacharparenright}{\kern0pt}}%
}%
\SNIP{SIGA-Paper-Statements:thm:sgm-gfix-ati-not-admissible+1-0}{%
\isakeywordONE{thm}\isamarkupfalse%
\ sgm{\isacharunderscore}{\kern0pt}gfix{\isacharunderscore}{\kern0pt}ati{\isacharunderscore}{\kern0pt}not{\isacharunderscore}{\kern0pt}admissible%
\isanewline%
}%
\SNIP{SIGA-Paper-Statements:thm:sgm-gfix-ati-not-admissible+1-1}{%
\isa{\isaconst{sri{\isacharunderscore}{\kern0pt}tab{\isacharunderscore}{\kern0pt}rev}\ \isavar{slt}\ \isavar{sR}\ \isavar{E}\ \isavar{ar}\ \isavar{lv}\ \isavar{ante}\ \isavar{arC}\ \isavar{anteC}\ {\isasymLongrightarrow}\ {\isasymnot}\ {\isacharparenleft}{\kern0pt}{\isasymforall}\isabound{{\isasymGamma}}\ \isabound{u}{\isachardot}{\kern0pt}\ \isaconst{prf{\isacharunderscore}{\kern0pt}derives{\isachardot}{\kern0pt}entails}\ {\isacharparenleft}{\kern0pt}\isaconst{sri{\isacharunderscore}{\kern0pt}host{\isachardot}{\kern0pt}sri{\isacharunderscore}{\kern0pt}derives}\ \isavar{E}\ \isavar{ar}\ \isavar{ante}\ {\isacharparenleft}{\kern0pt}\isaconst{sri{\isacharunderscore}{\kern0pt}tab{\isachardot}{\kern0pt}sgf{\isacharunderscore}{\kern0pt}gfix}\ \isavar{E}\ \isavar{ar}{\isacharparenright}{\kern0pt}\ {\isacharparenleft}{\kern0pt}{\isasymlambda}{\isacharunderscore}{\kern0pt}\ {\isacharunderscore}{\kern0pt}{\isachardot}{\kern0pt}\ {\isacharbrackleft}{\kern0pt}{\isacharbrackright}{\kern0pt}{\isacharparenright}{\kern0pt}{\isacharparenright}{\kern0pt}\ \isabound{{\isasymGamma}}\ {\isacharparenleft}{\kern0pt}\isactrlbold A\ \isactrlbold {\isasymcdot}\ {\isacharparenleft}{\kern0pt}\isactrlbold {\isasymlambda}{\isacharparenleft}{\kern0pt}{\isacharparenleft}{\kern0pt}{\isasymupharpoonleft}\isabound{u}{\isacharparenright}{\kern0pt}\ \isactrlbold {\isasymcdot}\ \isactrlbold v\isactrlsub {\isadigit{0}}\ \isactrlbold B{\isacharparenright}{\kern0pt}{\isacharparenright}{\kern0pt}{\isacharparenright}{\kern0pt}\ {\isasymlongrightarrow}\ \isaconst{prf{\isacharunderscore}{\kern0pt}derives{\isachardot}{\kern0pt}entails}\ {\isacharparenleft}{\kern0pt}\isaconst{sri{\isacharunderscore}{\kern0pt}host{\isachardot}{\kern0pt}sri{\isacharunderscore}{\kern0pt}derives}\ \isavar{E}\ \isavar{ar}\ \isavar{ante}\ {\isacharparenleft}{\kern0pt}\isaconst{sri{\isacharunderscore}{\kern0pt}tab{\isachardot}{\kern0pt}sgf{\isacharunderscore}{\kern0pt}gfix}\ \isavar{E}\ \isavar{ar}{\isacharparenright}{\kern0pt}\ {\isacharparenleft}{\kern0pt}{\isasymlambda}{\isacharunderscore}{\kern0pt}\ {\isacharunderscore}{\kern0pt}{\isachardot}{\kern0pt}\ {\isacharbrackleft}{\kern0pt}{\isacharbrackright}{\kern0pt}{\isacharparenright}{\kern0pt}{\isacharparenright}{\kern0pt}\ \isabound{{\isasymGamma}}\ {\isacharparenleft}{\kern0pt}\isactrlbold A\ \isactrlbold {\isasymcdot}\ \isabound{u}\ \isactrlbold B{\isacharparenright}{\kern0pt}{\isacharparenright}{\kern0pt}}%
}%
\SNIP{SIGA-Paper-Statements:context:gcalc-gfix+2-0}{%
\isakeywordONE{context}\isamarkupfalse%
\ gcalc{\isacharunderscore}{\kern0pt}gfix%
}%
\SNIP{SIGA-Paper-Statements:thm:gi-embed+1-0}{%
\isakeywordONE{thm}\isamarkupfalse%
\ gi{\isacharunderscore}{\kern0pt}embed%
\isanewline%
}%
\SNIP{SIGA-Paper-Statements:thm:gi-embed+1-1}{%
\isa{{\isasymlbrakk}\isaconst{gcalc{\isacharunderscore}{\kern0pt}gfix}\ \isavar{ent}{\isacharsemicolon}{\kern0pt}\ \isaconst{prf{\isacharunderscore}{\kern0pt}derives{\isachardot}{\kern0pt}entails}\ \isaconst{gi{\isachardot}{\kern0pt}derives}\ \isavar{H}\ \isavar{c}{\isasymrbrakk}\ {\isasymLongrightarrow}\ \isavar{ent}\ \isavar{H}\ \isavar{c}}%
}%
\SNIP{SIGA-Paper-Statements:thm:sgv-WF-gamma0-of-RCacc+1-0}{%
\isakeywordONE{thm}\isamarkupfalse%
\ sgv{\isacharunderscore}{\kern0pt}WF{\isacharunderscore}{\kern0pt}gamma{\isadigit{0}}{\isacharunderscore}{\kern0pt}of{\isacharunderscore}{\kern0pt}RCacc%
\isanewline%
}%
\SNIP{SIGA-Paper-Statements:thm:sgv-WF-gamma0-of-RCacc+1-1}{%
\isa{{\isasymlbrakk}\isaconst{gcalc{\isacharunderscore}{\kern0pt}gfix}\ \isavar{ent}{\isacharsemicolon}{\kern0pt}\ {\isasymAnd}\isabound{{\isasymGamma}}\ \isabound{c}\ \isabound{d}{\isachardot}{\kern0pt}\ {\isasymlbrakk}\isaconst{wfc}\ \isabound{{\isasymGamma}}{\isacharsemicolon}{\kern0pt}\ \isavar{ent}\ \isabound{{\isasymGamma}}\ {\isacharparenleft}{\kern0pt}\isabound{c}\ \isactrlbold N{\isacharparenright}{\kern0pt}{\isacharsemicolon}{\kern0pt}\ \isavar{ent}\ \isabound{{\isasymGamma}}\ {\isacharparenleft}{\kern0pt}\isabound{d}\ \isactrlbold N{\isacharparenright}{\kern0pt}{\isacharsemicolon}{\kern0pt}\ \isavar{ent}\ \isabound{{\isasymGamma}}\ {\isacharparenleft}{\kern0pt}\isaconst{rga{\isachardot}{\kern0pt}vAcc}\ \isactrlbold {\isasymcdot}\ \isabound{c}{\isacharparenright}{\kern0pt}{\isacharsemicolon}{\kern0pt}\ \isavar{ent}\ \isabound{{\isasymGamma}}\ {\isacharparenleft}{\kern0pt}\isaconst{rga{\isachardot}{\kern0pt}vAcc}\ \isactrlbold {\isasymcdot}\ \isabound{d}{\isacharparenright}{\kern0pt}{\isasymrbrakk}\ {\isasymLongrightarrow}\ \isavar{ent}\ \isabound{{\isasymGamma}}\ {\isacharparenleft}{\kern0pt}\isaconst{rga{\isachardot}{\kern0pt}RC}\ \isabound{c}\ \isabound{d}{\isacharparenright}{\kern0pt}{\isasymrbrakk}\ {\isasymLongrightarrow}\ \isavar{ent}\ {\isasymemptyset}\ {\isacharparenleft}{\kern0pt}\isaconst{rga{\isachardot}{\kern0pt}trmWF}\ \isaconst{rga{\isachardot}{\kern0pt}trmNatD}\ \isaconst{rga{\isachardot}{\kern0pt}vOp}{\isacharparenright}{\kern0pt}}%
}%
\SNIP{SIGA-Paper-Statements:thm:sgv-RCacc-of-accbiv+1-0}{%
\isakeywordONE{thm}\isamarkupfalse%
\ sgv{\isacharunderscore}{\kern0pt}RCacc{\isacharunderscore}{\kern0pt}of{\isacharunderscore}{\kern0pt}accbiv%
\isanewline%
}%
\SNIP{SIGA-Paper-Statements:thm:sgv-RCacc-of-accbiv+1-1}{%
\isa{{\isasymlbrakk}\isaconst{gcalc{\isacharunderscore}{\kern0pt}gfix}\ \isavar{ent}{\isacharsemicolon}{\kern0pt}\ \isaconst{gcalc{\isacharunderscore}{\kern0pt}accbiv}\ \isavar{ent}\ \isaconst{rga{\isachardot}{\kern0pt}vOp}{\isacharsemicolon}{\kern0pt}\ \isaconst{wfc}\ \isavar{{\isasymGamma}}{\isacharsemicolon}{\kern0pt}\ \isavar{ent}\ \isavar{{\isasymGamma}}\ {\isacharparenleft}{\kern0pt}\isavar{c}\ \isactrlbold N{\isacharparenright}{\kern0pt}{\isacharsemicolon}{\kern0pt}\ \isavar{ent}\ \isavar{{\isasymGamma}}\ {\isacharparenleft}{\kern0pt}\isavar{d}\ \isactrlbold N{\isacharparenright}{\kern0pt}{\isacharsemicolon}{\kern0pt}\ \isavar{ent}\ \isavar{{\isasymGamma}}\ {\isacharparenleft}{\kern0pt}\isaconst{rga{\isachardot}{\kern0pt}vAcc}\ \isactrlbold {\isasymcdot}\ \isavar{c}{\isacharparenright}{\kern0pt}{\isacharsemicolon}{\kern0pt}\ \isavar{ent}\ \isavar{{\isasymGamma}}\ {\isacharparenleft}{\kern0pt}\isaconst{rga{\isachardot}{\kern0pt}vAcc}\ \isactrlbold {\isasymcdot}\ \isavar{d}{\isacharparenright}{\kern0pt}{\isasymrbrakk}\ {\isasymLongrightarrow}\ \isavar{ent}\ \isavar{{\isasymGamma}}\ {\isacharparenleft}{\kern0pt}\isaconst{rga{\isachardot}{\kern0pt}RC}\ \isavar{c}\ \isavar{d}{\isacharparenright}{\kern0pt}}%
}%
\SNIP{SIGA-Paper-Statements:thm:g-WF-gamma0-of-accbiv+1-0}{%
\isakeywordONE{thm}\isamarkupfalse%
\ g{\isacharunderscore}{\kern0pt}WF{\isacharunderscore}{\kern0pt}gamma{\isadigit{0}}{\isacharunderscore}{\kern0pt}of{\isacharunderscore}{\kern0pt}accbiv%
\isanewline%
}%
\SNIP{SIGA-Paper-Statements:thm:g-WF-gamma0-of-accbiv+1-1}{%
\isa{{\isasymlbrakk}\isaconst{gcalc{\isacharunderscore}{\kern0pt}gfix}\ \isavar{ent}{\isacharsemicolon}{\kern0pt}\ \isaconst{gcalc{\isacharunderscore}{\kern0pt}accbiv}\ \isavar{ent}\ \isaconst{rga{\isachardot}{\kern0pt}vOp}{\isasymrbrakk}\ {\isasymLongrightarrow}\ \isavar{ent}\ {\isasymemptyset}\ {\isacharparenleft}{\kern0pt}\isaconst{rga{\isachardot}{\kern0pt}trmWF}\ \isaconst{rga{\isachardot}{\kern0pt}trmNatD}\ \isaconst{rga{\isachardot}{\kern0pt}vOp}{\isacharparenright}{\kern0pt}}%
}%
\SNIP{SIGA-Paper-Statements:thm:g-accbiv-of-WF-gamma0+1-0}{%
\isakeywordONE{thm}\isamarkupfalse%
\ g{\isacharunderscore}{\kern0pt}accbiv{\isacharunderscore}{\kern0pt}of{\isacharunderscore}{\kern0pt}WF{\isacharunderscore}{\kern0pt}gamma{\isadigit{0}}%
\isanewline%
}%
\SNIP{SIGA-Paper-Statements:thm:g-accbiv-of-WF-gamma0+1-1}{%
\isa{{\isasymlbrakk}\isaconst{gcalc{\isacharunderscore}{\kern0pt}gfix}\ \isavar{ent}{\isacharsemicolon}{\kern0pt}\ \isavar{ent}\ {\isasymemptyset}\ {\isacharparenleft}{\kern0pt}\isaconst{rga{\isachardot}{\kern0pt}trmWF}\ \isaconst{rga{\isachardot}{\kern0pt}trmNatD}\ \isaconst{rga{\isachardot}{\kern0pt}vOp}{\isacharparenright}{\kern0pt}{\isasymrbrakk}\ {\isasymLongrightarrow}\ \isaconst{gcalc{\isacharunderscore}{\kern0pt}accbiv}\ \isavar{ent}\ \isaconst{rga{\isachardot}{\kern0pt}vOp}}%
}%
\SNIP{SIGA-Paper-Statements:thm:vk-RCall-main+1-0}{%
\isakeywordONE{thm}\isamarkupfalse%
\ vk{\isacharunderscore}{\kern0pt}RCall{\isacharunderscore}{\kern0pt}main%
\isanewline%
}%
\SNIP{SIGA-Paper-Statements:thm:vk-RCall-main+1-1}{%
\isa{{\isasymlbrakk}\isaconst{gcalc{\isacharunderscore}{\kern0pt}gfix}\ \isavar{ent}{\isacharsemicolon}{\kern0pt}\ \isaconst{gcalc{\isacharunderscore}{\kern0pt}accbiv}\ \isavar{ent}\ \isaconst{rga{\isachardot}{\kern0pt}vOp}{\isacharsemicolon}{\kern0pt}\ \isaconst{wfc}\ \isavar{{\isasymGamma}}{\isacharsemicolon}{\kern0pt}\ \isavar{ent}\ \isavar{{\isasymGamma}}\ {\isacharparenleft}{\kern0pt}\isavar{c}\ \isactrlbold N{\isacharparenright}{\kern0pt}{\isacharsemicolon}{\kern0pt}\ \isavar{ent}\ \isavar{{\isasymGamma}}\ {\isacharparenleft}{\kern0pt}\isaconst{rga{\isachardot}{\kern0pt}vAcc}\ \isactrlbold {\isasymcdot}\ \isavar{c}{\isacharparenright}{\kern0pt}{\isasymrbrakk}\ {\isasymLongrightarrow}\ \isavar{ent}\ \isavar{{\isasymGamma}}\ {\isacharparenleft}{\kern0pt}\isaconst{rga{\isachardot}{\kern0pt}RCall}\ \isavar{c}{\isacharparenright}{\kern0pt}}%
}%
\SNIP{SIGA-Paper-Statements:context:sgf-ex+5-0}{%
\isakeywordONE{context}\isamarkupfalse%
\ sgf{\isacharunderscore}{\kern0pt}ex%
}%
\SNIP{SIGA-Paper-Statements:thm:sgf-acc-pos+1-0}{%
\isakeywordONE{thm}\isamarkupfalse%
\ sgf{\isacharunderscore}{\kern0pt}acc{\isacharunderscore}{\kern0pt}pos%
\isanewline%
}%
\SNIP{SIGA-Paper-Statements:thm:sgf-acc-pos+1-1}{%
\isa{\isaconst{sgf{\isacharunderscore}{\kern0pt}ex}\ \isavar{slt}\ \isavar{sR}\ \isavar{E}\ \isavar{ar}\ \isavar{lv}\ \isavar{ante}\ \isavar{k{\isadigit{0}}{\isachardot}{\kern0pt}{\isadigit{0}}}\ {\isasymLongrightarrow}\ \isaconst{sri{\isacharunderscore}{\kern0pt}tab{\isachardot}{\kern0pt}sgf{\isacharunderscore}{\kern0pt}pos}\ \isavar{E}\ \isavar{ar}\ {\isadigit{1}}\ {\isacharparenleft}{\kern0pt}\isaconst{sgf{\isacharunderscore}{\kern0pt}ex{\isachardot}{\kern0pt}sgf{\isacharunderscore}{\kern0pt}accPhi}\ \isavar{k{\isadigit{0}}{\isachardot}{\kern0pt}{\isadigit{0}}}{\isacharparenright}{\kern0pt}}%
}%
\SNIP{SIGA-Paper-Statements:thm:sgf-acc-W-num+1-0}{%
\isakeywordONE{thm}\isamarkupfalse%
\ sgf{\isacharunderscore}{\kern0pt}acc{\isacharunderscore}{\kern0pt}W{\isacharunderscore}{\kern0pt}num%
\isanewline%
}%
\SNIP{SIGA-Paper-Statements:thm:sgf-acc-W-num+1-1}{%
\isa{{\isasymlbrakk}\isaconst{sgf{\isacharunderscore}{\kern0pt}ex}\ \isavar{slt}\ \isavar{sR}\ \isavar{E}\ \isavar{ar}\ \isavar{lv}\ \isavar{ante}\ \isavar{k{\isadigit{0}}{\isachardot}{\kern0pt}{\isadigit{0}}}{\isacharsemicolon}{\kern0pt}\ {\isasymAnd}\isabound{x}\ \isabound{y}{\isachardot}{\kern0pt}\ \isavar{ante}\ \isavar{k{\isadigit{0}}{\isachardot}{\kern0pt}{\isadigit{0}}}\ {\isacharbrackleft}{\kern0pt}\isabound{x}{\isacharcomma}{\kern0pt}\ \isabound{y}{\isacharbrackright}{\kern0pt}\ {\isacharequal}{\kern0pt}\ \isactrlbold S\ \isabound{y}\ \isactrlbold {\isacharequal}{\kern0pt}\ \isabound{x}{\isasymrbrakk}\ {\isasymLongrightarrow}\ \isaconst{prf{\isacharunderscore}{\kern0pt}derives{\isachardot}{\kern0pt}entails}\ {\isacharparenleft}{\kern0pt}\isaconst{sri{\isacharunderscore}{\kern0pt}host{\isachardot}{\kern0pt}sri{\isacharunderscore}{\kern0pt}derives}\ \isavar{E}\ \isavar{ar}\ \isavar{ante}\ {\isacharparenleft}{\kern0pt}\isaconst{sri{\isacharunderscore}{\kern0pt}tab{\isachardot}{\kern0pt}sgf{\isacharunderscore}{\kern0pt}gfix}\ \isavar{E}\ \isavar{ar}{\isacharparenright}{\kern0pt}\ {\isacharparenleft}{\kern0pt}{\isasymlambda}{\isacharunderscore}{\kern0pt}\ {\isacharunderscore}{\kern0pt}{\isachardot}{\kern0pt}\ {\isacharbrackleft}{\kern0pt}{\isacharbrackright}{\kern0pt}{\isacharparenright}{\kern0pt}{\isacharparenright}{\kern0pt}\ {\isasymemptyset}\ {\isacharparenleft}{\kern0pt}\isaconst{sgf{\isacharunderscore}{\kern0pt}Gfix}\ {\isacharparenleft}{\kern0pt}\isaconst{sgf{\isacharunderscore}{\kern0pt}ex{\isachardot}{\kern0pt}sgf{\isacharunderscore}{\kern0pt}accPhi}\ \isavar{k{\isadigit{0}}{\isachardot}{\kern0pt}{\isadigit{0}}}{\isacharparenright}{\kern0pt}\ \isactrlbold {\isasymcdot}\ {\isacharparenleft}{\kern0pt}\isactrlbold n\isavar{n}{\isacharparenright}{\kern0pt}{\isacharparenright}{\kern0pt}}%
}%
\SNIP{SIGA-Paper-Statements:thm:sgf-acc-W-any+1-0}{%
\isakeywordONE{thm}\isamarkupfalse%
\ sgf{\isacharunderscore}{\kern0pt}acc{\isacharunderscore}{\kern0pt}W{\isacharunderscore}{\kern0pt}any%
\isanewline%
}%
\SNIP{SIGA-Paper-Statements:thm:sgf-acc-W-any+1-1}{%
\isa{{\isasymlbrakk}\isaconst{sgf{\isacharunderscore}{\kern0pt}ex}\ \isavar{slt}\ \isavar{sR}\ \isavar{E}\ \isavar{ar}\ \isavar{lv}\ \isavar{ante}\ \isavar{k{\isadigit{0}}{\isachardot}{\kern0pt}{\isadigit{0}}}{\isacharsemicolon}{\kern0pt}\ {\isasymAnd}\isabound{x}\ \isabound{y}{\isachardot}{\kern0pt}\ \isavar{ante}\ \isavar{k{\isadigit{0}}{\isachardot}{\kern0pt}{\isadigit{0}}}\ {\isacharbrackleft}{\kern0pt}\isabound{x}{\isacharcomma}{\kern0pt}\ \isabound{y}{\isacharbrackright}{\kern0pt}\ {\isacharequal}{\kern0pt}\ \isactrlbold S\ \isabound{y}\ \isactrlbold {\isacharequal}{\kern0pt}\ \isabound{x}{\isacharsemicolon}{\kern0pt}\ \isaconst{prf{\isacharunderscore}{\kern0pt}derives{\isachardot}{\kern0pt}entails}\ {\isacharparenleft}{\kern0pt}\isaconst{sri{\isacharunderscore}{\kern0pt}host{\isachardot}{\kern0pt}sri{\isacharunderscore}{\kern0pt}derives}\ \isavar{E}\ \isavar{ar}\ \isavar{ante}\ {\isacharparenleft}{\kern0pt}\isaconst{sri{\isacharunderscore}{\kern0pt}tab{\isachardot}{\kern0pt}sgf{\isacharunderscore}{\kern0pt}gfix}\ \isavar{E}\ \isavar{ar}{\isacharparenright}{\kern0pt}\ {\isacharparenleft}{\kern0pt}{\isasymlambda}{\isacharunderscore}{\kern0pt}\ {\isacharunderscore}{\kern0pt}{\isachardot}{\kern0pt}\ {\isacharbrackleft}{\kern0pt}{\isacharbrackright}{\kern0pt}{\isacharparenright}{\kern0pt}{\isacharparenright}{\kern0pt}\ \isavar{{\isasymGamma}}\ {\isacharparenleft}{\kern0pt}\isavar{x}\ \isactrlbold N{\isacharparenright}{\kern0pt}{\isasymrbrakk}\ {\isasymLongrightarrow}\ \isaconst{prf{\isacharunderscore}{\kern0pt}derives{\isachardot}{\kern0pt}entails}\ {\isacharparenleft}{\kern0pt}\isaconst{sri{\isacharunderscore}{\kern0pt}host{\isachardot}{\kern0pt}sri{\isacharunderscore}{\kern0pt}derives}\ \isavar{E}\ \isavar{ar}\ \isavar{ante}\ {\isacharparenleft}{\kern0pt}\isaconst{sri{\isacharunderscore}{\kern0pt}tab{\isachardot}{\kern0pt}sgf{\isacharunderscore}{\kern0pt}gfix}\ \isavar{E}\ \isavar{ar}{\isacharparenright}{\kern0pt}\ {\isacharparenleft}{\kern0pt}{\isasymlambda}{\isacharunderscore}{\kern0pt}\ {\isacharunderscore}{\kern0pt}{\isachardot}{\kern0pt}\ {\isacharbrackleft}{\kern0pt}{\isacharbrackright}{\kern0pt}{\isacharparenright}{\kern0pt}{\isacharparenright}{\kern0pt}\ \isavar{{\isasymGamma}}\ {\isacharparenleft}{\kern0pt}\isaconst{sgf{\isacharunderscore}{\kern0pt}Gfix}\ {\isacharparenleft}{\kern0pt}\isaconst{sgf{\isacharunderscore}{\kern0pt}ex{\isachardot}{\kern0pt}sgf{\isacharunderscore}{\kern0pt}accPhi}\ \isavar{k{\isadigit{0}}{\isachardot}{\kern0pt}{\isadigit{0}}}{\isacharparenright}{\kern0pt}\ \isactrlbold {\isasymcdot}\ \isavar{x}{\isacharparenright}{\kern0pt}}%
}%
\SNIP{SIGA-Paper-Statements:thm:sgr-pW-iff-acc+1-0}{%
\isakeywordONE{thm}\isamarkupfalse%
\ sgr{\isacharunderscore}{\kern0pt}pW{\isacharunderscore}{\kern0pt}iff{\isacharunderscore}{\kern0pt}acc%
\isanewline%
}%
\SNIP{SIGA-Paper-Statements:thm:sgr-pW-iff-acc+1-1}{%
\isa{{\isasymlbrakk}\isaconst{sgf{\isacharunderscore}{\kern0pt}ex}\ \isavar{slt}\ \isavar{sR}\ \isavar{E}\ \isavar{ar}\ \isavar{lv}\ \isavar{ante}\ \isavar{k{\isadigit{0}}{\isachardot}{\kern0pt}{\isadigit{0}}}{\isacharsemicolon}{\kern0pt}\ {\isasymAnd}\isabound{x}\ \isabound{y}{\isachardot}{\kern0pt}\ \isavar{ante}\ \isavar{k{\isadigit{0}}{\isachardot}{\kern0pt}{\isadigit{0}}}\ {\isacharbrackleft}{\kern0pt}\isabound{x}{\isacharcomma}{\kern0pt}\ \isabound{y}{\isacharbrackright}{\kern0pt}\ {\isacharequal}{\kern0pt}\ \isactrlbold S\ \isabound{y}\ \isactrlbold {\isacharequal}{\kern0pt}\ \isabound{x}{\isacharsemicolon}{\kern0pt}\ \isaconst{wfcW}\ {\isacharparenleft}{\kern0pt}\isaconst{wftx}\ \isavar{E}{\isacharparenright}{\kern0pt}\ \isavar{{\isasymGamma}}{\isacharsemicolon}{\kern0pt}\ \isaconst{prf{\isacharunderscore}{\kern0pt}derives{\isachardot}{\kern0pt}entails}\ {\isacharparenleft}{\kern0pt}\isaconst{sri{\isacharunderscore}{\kern0pt}host{\isachardot}{\kern0pt}sri{\isacharunderscore}{\kern0pt}derives}\ \isavar{E}\ \isavar{ar}\ \isavar{ante}\ {\isacharparenleft}{\kern0pt}\isaconst{sri{\isacharunderscore}{\kern0pt}tab{\isachardot}{\kern0pt}sgf{\isacharunderscore}{\kern0pt}gfix}\ \isavar{E}\ \isavar{ar}{\isacharparenright}{\kern0pt}\ {\isacharparenleft}{\kern0pt}{\isasymlambda}{\isacharunderscore}{\kern0pt}\ {\isacharunderscore}{\kern0pt}{\isachardot}{\kern0pt}\ {\isacharbrackleft}{\kern0pt}{\isacharbrackright}{\kern0pt}{\isacharparenright}{\kern0pt}{\isacharparenright}{\kern0pt}\ \isavar{{\isasymGamma}}\ {\isacharparenleft}{\kern0pt}\isavar{x}\ \isactrlbold N{\isacharparenright}{\kern0pt}{\isasymrbrakk}\ {\isasymLongrightarrow}\ \isaconst{prf{\isacharunderscore}{\kern0pt}derives{\isachardot}{\kern0pt}entails}\ {\isacharparenleft}{\kern0pt}\isaconst{sri{\isacharunderscore}{\kern0pt}host{\isachardot}{\kern0pt}sri{\isacharunderscore}{\kern0pt}derives}\ \isavar{E}\ \isavar{ar}\ \isavar{ante}\ {\isacharparenleft}{\kern0pt}\isaconst{sri{\isacharunderscore}{\kern0pt}tab{\isachardot}{\kern0pt}sgf{\isacharunderscore}{\kern0pt}gfix}\ \isavar{E}\ \isavar{ar}{\isacharparenright}{\kern0pt}\ {\isacharparenleft}{\kern0pt}{\isasymlambda}{\isacharunderscore}{\kern0pt}\ {\isacharunderscore}{\kern0pt}{\isachardot}{\kern0pt}\ {\isacharbrackleft}{\kern0pt}{\isacharbrackright}{\kern0pt}{\isacharparenright}{\kern0pt}{\isacharparenright}{\kern0pt}\ \isavar{{\isasymGamma}}\ {\isacharparenleft}{\kern0pt}\isaconst{sgf{\isacharunderscore}{\kern0pt}Gfix}\ {\isacharparenleft}{\kern0pt}\isaconst{sgf{\isacharunderscore}{\kern0pt}ex{\isachardot}{\kern0pt}sgf{\isacharunderscore}{\kern0pt}accPhi}\ \isavar{k{\isadigit{0}}{\isachardot}{\kern0pt}{\isadigit{0}}}{\isacharparenright}{\kern0pt}\ \isactrlbold {\isasymcdot}\ \isavar{x}{\isacharparenright}{\kern0pt}\ {\isacharequal}{\kern0pt}\ \isaconst{prf{\isacharunderscore}{\kern0pt}derives{\isachardot}{\kern0pt}entails}\ {\isacharparenleft}{\kern0pt}\isaconst{sri{\isacharunderscore}{\kern0pt}host{\isachardot}{\kern0pt}sri{\isacharunderscore}{\kern0pt}derives}\ \isavar{E}\ \isavar{ar}\ \isavar{ante}\ {\isacharparenleft}{\kern0pt}\isaconst{sri{\isacharunderscore}{\kern0pt}tab{\isachardot}{\kern0pt}sgf{\isacharunderscore}{\kern0pt}gfix}\ \isavar{E}\ \isavar{ar}{\isacharparenright}{\kern0pt}\ {\isacharparenleft}{\kern0pt}{\isasymlambda}{\isacharunderscore}{\kern0pt}\ {\isacharunderscore}{\kern0pt}{\isachardot}{\kern0pt}\ {\isacharbrackleft}{\kern0pt}{\isacharbrackright}{\kern0pt}{\isacharparenright}{\kern0pt}{\isacharparenright}{\kern0pt}\ \isavar{{\isasymGamma}}\ {\isacharparenleft}{\kern0pt}\isaconst{trmAcc}\ \isaconst{sgr{\isacharunderscore}{\kern0pt}predR}\ \isactrlbold {\isasymcdot}\ \isavar{x}{\isacharparenright}{\kern0pt}}%
}%
\SNIP{SIGA-Paper-Statements:thm:sgr-pacc-all+1-0}{%
\isakeywordONE{thm}\isamarkupfalse%
\ sgr{\isacharunderscore}{\kern0pt}pacc{\isacharunderscore}{\kern0pt}all%
\isanewline%
}%
\SNIP{SIGA-Paper-Statements:thm:sgr-pacc-all+1-1}{%
\isa{{\isasymlbrakk}\isaconst{sgf{\isacharunderscore}{\kern0pt}ex}\ \isavar{slt}\ \isavar{sR}\ \isavar{E}\ \isavar{ar}\ \isavar{lv}\ \isavar{ante}\ \isavar{k{\isadigit{0}}{\isachardot}{\kern0pt}{\isadigit{0}}}{\isacharsemicolon}{\kern0pt}\ {\isasymAnd}\isabound{x}\ \isabound{y}{\isachardot}{\kern0pt}\ \isavar{ante}\ \isavar{k{\isadigit{0}}{\isachardot}{\kern0pt}{\isadigit{0}}}\ {\isacharbrackleft}{\kern0pt}\isabound{x}{\isacharcomma}{\kern0pt}\ \isabound{y}{\isacharbrackright}{\kern0pt}\ {\isacharequal}{\kern0pt}\ \isactrlbold S\ \isabound{y}\ \isactrlbold {\isacharequal}{\kern0pt}\ \isabound{x}{\isasymrbrakk}\ {\isasymLongrightarrow}\ \isaconst{prf{\isacharunderscore}{\kern0pt}derives{\isachardot}{\kern0pt}entails}\ {\isacharparenleft}{\kern0pt}\isaconst{sri{\isacharunderscore}{\kern0pt}host{\isachardot}{\kern0pt}sri{\isacharunderscore}{\kern0pt}derives}\ \isavar{E}\ \isavar{ar}\ \isavar{ante}\ {\isacharparenleft}{\kern0pt}\isaconst{sri{\isacharunderscore}{\kern0pt}tab{\isachardot}{\kern0pt}sgf{\isacharunderscore}{\kern0pt}gfix}\ \isavar{E}\ \isavar{ar}{\isacharparenright}{\kern0pt}\ {\isacharparenleft}{\kern0pt}{\isasymlambda}{\isacharunderscore}{\kern0pt}\ {\isacharunderscore}{\kern0pt}{\isachardot}{\kern0pt}\ {\isacharbrackleft}{\kern0pt}{\isacharbrackright}{\kern0pt}{\isacharparenright}{\kern0pt}{\isacharparenright}{\kern0pt}\ {\isasymemptyset}\ {\isacharparenleft}{\kern0pt}\isactrlbold A\ \isactrlbold {\isasymcdot}\ {\isacharparenleft}{\kern0pt}\isactrlbold {\isasymlambda}\isaconst{trmAcc}\ \isaconst{sgr{\isacharunderscore}{\kern0pt}predR}\ \isactrlbold {\isasymcdot}\ \isactrlbold v\isactrlsub {\isadigit{0}}{\isacharparenright}{\kern0pt}{\isacharparenright}{\kern0pt}}%
}%
\SNIP{SIGA-Paper-Statements:context:sgv-exG+5-0}{%
\isakeywordONE{context}\isamarkupfalse%
\ sgv{\isacharunderscore}{\kern0pt}exG%
}%
\SNIP{SIGA-Paper-Statements:thm:sgv-RCall-main+1-0}{%
\isakeywordONE{thm}\isamarkupfalse%
\ sgv{\isacharunderscore}{\kern0pt}RCall{\isacharunderscore}{\kern0pt}main%
\isanewline%
}%
\SNIP{SIGA-Paper-Statements:thm:sgv-RCall-main+1-1}{%
\isa{{\isasymlbrakk}\isaconst{sgv{\isacharunderscore}{\kern0pt}exG}\ \isavar{slt}\ \isavar{sR}\ \isavar{E}\ \isavar{ar}\ \isavar{lv}\ \isavar{ante}\ \isavar{X}\ \isavar{kV}{\isacharsemicolon}{\kern0pt}\ \isaconst{wfcW}\ {\isacharparenleft}{\kern0pt}\isaconst{wftx}\ \isavar{E}{\isacharparenright}{\kern0pt}\ \isavar{{\isasymGamma}}{\isacharsemicolon}{\kern0pt}\ \isaconst{wft}\ \isavar{c}{\isacharsemicolon}{\kern0pt}\ \isaconst{prf{\isacharunderscore}{\kern0pt}derives{\isachardot}{\kern0pt}entails}\ {\isacharparenleft}{\kern0pt}\isaconst{sri{\isacharunderscore}{\kern0pt}host{\isachardot}{\kern0pt}sri{\isacharunderscore}{\kern0pt}derives}\ \isavar{E}\ \isavar{ar}\ \isavar{ante}\ \isavar{X}\ {\isacharparenleft}{\kern0pt}{\isasymlambda}{\isacharunderscore}{\kern0pt}\ {\isacharunderscore}{\kern0pt}{\isachardot}{\kern0pt}\ {\isacharbrackleft}{\kern0pt}{\isacharbrackright}{\kern0pt}{\isacharparenright}{\kern0pt}{\isacharparenright}{\kern0pt}\ \isavar{{\isasymGamma}}\ {\isacharparenleft}{\kern0pt}\isavar{c}\ \isactrlbold N{\isacharparenright}{\kern0pt}{\isacharsemicolon}{\kern0pt}\ \isaconst{prf{\isacharunderscore}{\kern0pt}derives{\isachardot}{\kern0pt}entails}\ {\isacharparenleft}{\kern0pt}\isaconst{sri{\isacharunderscore}{\kern0pt}host{\isachardot}{\kern0pt}sri{\isacharunderscore}{\kern0pt}derives}\ \isavar{E}\ \isavar{ar}\ \isavar{ante}\ \isavar{X}\ {\isacharparenleft}{\kern0pt}{\isasymlambda}{\isacharunderscore}{\kern0pt}\ {\isacharunderscore}{\kern0pt}{\isachardot}{\kern0pt}\ {\isacharbrackleft}{\kern0pt}{\isacharbrackright}{\kern0pt}{\isacharparenright}{\kern0pt}{\isacharparenright}{\kern0pt}\ \isavar{{\isasymGamma}}\ {\isacharparenleft}{\kern0pt}\isaconst{vAcc}\ \isactrlbold {\isasymcdot}\ \isavar{c}{\isacharparenright}{\kern0pt}{\isasymrbrakk}\ {\isasymLongrightarrow}\ \isaconst{prf{\isacharunderscore}{\kern0pt}derives{\isachardot}{\kern0pt}entails}\ {\isacharparenleft}{\kern0pt}\isaconst{sri{\isacharunderscore}{\kern0pt}host{\isachardot}{\kern0pt}sri{\isacharunderscore}{\kern0pt}derives}\ \isavar{E}\ \isavar{ar}\ \isavar{ante}\ \isavar{X}\ {\isacharparenleft}{\kern0pt}{\isasymlambda}{\isacharunderscore}{\kern0pt}\ {\isacharunderscore}{\kern0pt}{\isachardot}{\kern0pt}\ {\isacharbrackleft}{\kern0pt}{\isacharbrackright}{\kern0pt}{\isacharparenright}{\kern0pt}{\isacharparenright}{\kern0pt}\ \isavar{{\isasymGamma}}\ {\isacharparenleft}{\kern0pt}\isaconst{sgv{\isacharunderscore}{\kern0pt}exG{\isachardot}{\kern0pt}sgv{\isacharunderscore}{\kern0pt}RCs}\ \isavar{kV}\ \isavar{c}{\isacharparenright}{\kern0pt}}%
}%
\SNIP{SIGA-Paper-Statements:thm:sgv-RC-of-acc+1-0}{%
\isakeywordONE{thm}\isamarkupfalse%
\ sgv{\isacharunderscore}{\kern0pt}RC{\isacharunderscore}{\kern0pt}of{\isacharunderscore}{\kern0pt}acc%
\isanewline%
}%
\SNIP{SIGA-Paper-Statements:thm:sgv-RC-of-acc+1-1}{%
\isa{{\isasymlbrakk}\isaconst{sgv{\isacharunderscore}{\kern0pt}exG}\ \isavar{slt}\ \isavar{sR}\ \isavar{E}\ \isavar{ar}\ \isavar{lv}\ \isavar{ante}\ \isavar{X}\ \isavar{kV}{\isacharsemicolon}{\kern0pt}\ \isaconst{wfcW}\ {\isacharparenleft}{\kern0pt}\isaconst{wftx}\ \isavar{E}{\isacharparenright}{\kern0pt}\ \isavar{{\isasymGamma}}{\isacharsemicolon}{\kern0pt}\ \isaconst{wft}\ \isavar{c}{\isacharsemicolon}{\kern0pt}\ \isaconst{wft}\ \isavar{d}{\isacharsemicolon}{\kern0pt}\ \isaconst{prf{\isacharunderscore}{\kern0pt}derives{\isachardot}{\kern0pt}entails}\ {\isacharparenleft}{\kern0pt}\isaconst{sri{\isacharunderscore}{\kern0pt}host{\isachardot}{\kern0pt}sri{\isacharunderscore}{\kern0pt}derives}\ \isavar{E}\ \isavar{ar}\ \isavar{ante}\ \isavar{X}\ {\isacharparenleft}{\kern0pt}{\isasymlambda}{\isacharunderscore}{\kern0pt}\ {\isacharunderscore}{\kern0pt}{\isachardot}{\kern0pt}\ {\isacharbrackleft}{\kern0pt}{\isacharbrackright}{\kern0pt}{\isacharparenright}{\kern0pt}{\isacharparenright}{\kern0pt}\ \isavar{{\isasymGamma}}\ {\isacharparenleft}{\kern0pt}\isavar{c}\ \isactrlbold N{\isacharparenright}{\kern0pt}{\isacharsemicolon}{\kern0pt}\ \isaconst{prf{\isacharunderscore}{\kern0pt}derives{\isachardot}{\kern0pt}entails}\ {\isacharparenleft}{\kern0pt}\isaconst{sri{\isacharunderscore}{\kern0pt}host{\isachardot}{\kern0pt}sri{\isacharunderscore}{\kern0pt}derives}\ \isavar{E}\ \isavar{ar}\ \isavar{ante}\ \isavar{X}\ {\isacharparenleft}{\kern0pt}{\isasymlambda}{\isacharunderscore}{\kern0pt}\ {\isacharunderscore}{\kern0pt}{\isachardot}{\kern0pt}\ {\isacharbrackleft}{\kern0pt}{\isacharbrackright}{\kern0pt}{\isacharparenright}{\kern0pt}{\isacharparenright}{\kern0pt}\ \isavar{{\isasymGamma}}\ {\isacharparenleft}{\kern0pt}\isavar{d}\ \isactrlbold N{\isacharparenright}{\kern0pt}{\isacharsemicolon}{\kern0pt}\ \isaconst{prf{\isacharunderscore}{\kern0pt}derives{\isachardot}{\kern0pt}entails}\ {\isacharparenleft}{\kern0pt}\isaconst{sri{\isacharunderscore}{\kern0pt}host{\isachardot}{\kern0pt}sri{\isacharunderscore}{\kern0pt}derives}\ \isavar{E}\ \isavar{ar}\ \isavar{ante}\ \isavar{X}\ {\isacharparenleft}{\kern0pt}{\isasymlambda}{\isacharunderscore}{\kern0pt}\ {\isacharunderscore}{\kern0pt}{\isachardot}{\kern0pt}\ {\isacharbrackleft}{\kern0pt}{\isacharbrackright}{\kern0pt}{\isacharparenright}{\kern0pt}{\isacharparenright}{\kern0pt}\ \isavar{{\isasymGamma}}\ {\isacharparenleft}{\kern0pt}\isaconst{vAcc}\ \isactrlbold {\isasymcdot}\ \isavar{c}{\isacharparenright}{\kern0pt}{\isacharsemicolon}{\kern0pt}\ \isaconst{prf{\isacharunderscore}{\kern0pt}derives{\isachardot}{\kern0pt}entails}\ {\isacharparenleft}{\kern0pt}\isaconst{sri{\isacharunderscore}{\kern0pt}host{\isachardot}{\kern0pt}sri{\isacharunderscore}{\kern0pt}derives}\ \isavar{E}\ \isavar{ar}\ \isavar{ante}\ \isavar{X}\ {\isacharparenleft}{\kern0pt}{\isasymlambda}{\isacharunderscore}{\kern0pt}\ {\isacharunderscore}{\kern0pt}{\isachardot}{\kern0pt}\ {\isacharbrackleft}{\kern0pt}{\isacharbrackright}{\kern0pt}{\isacharparenright}{\kern0pt}{\isacharparenright}{\kern0pt}\ \isavar{{\isasymGamma}}\ {\isacharparenleft}{\kern0pt}\isaconst{vAcc}\ \isactrlbold {\isasymcdot}\ \isavar{d}{\isacharparenright}{\kern0pt}{\isasymrbrakk}\ {\isasymLongrightarrow}\ \isaconst{prf{\isacharunderscore}{\kern0pt}derives{\isachardot}{\kern0pt}entails}\ {\isacharparenleft}{\kern0pt}\isaconst{sri{\isacharunderscore}{\kern0pt}host{\isachardot}{\kern0pt}sri{\isacharunderscore}{\kern0pt}derives}\ \isavar{E}\ \isavar{ar}\ \isavar{ante}\ \isavar{X}\ {\isacharparenleft}{\kern0pt}{\isasymlambda}{\isacharunderscore}{\kern0pt}\ {\isacharunderscore}{\kern0pt}{\isachardot}{\kern0pt}\ {\isacharbrackleft}{\kern0pt}{\isacharbrackright}{\kern0pt}{\isacharparenright}{\kern0pt}{\isacharparenright}{\kern0pt}\ \isavar{{\isasymGamma}}\ {\isacharparenleft}{\kern0pt}\isaconst{RC}\ \isavar{c}\ \isavar{d}{\isacharparenright}{\kern0pt}}%
}%
\SNIP{SIGA-Paper-Statements:thm:sgv-accbiv-R+1-0}{%
\isakeywordONE{thm}\isamarkupfalse%
\ sgv{\isacharunderscore}{\kern0pt}accbiv{\isacharunderscore}{\kern0pt}R%
\isanewline%
}%
\SNIP{SIGA-Paper-Statements:thm:sgv-accbiv-R+1-1}{%
\isa{\isaconst{sgv{\isacharunderscore}{\kern0pt}exG}\ \isavar{slt}\ \isavar{sR}\ \isavar{E}\ \isavar{ar}\ \isavar{lv}\ \isavar{ante}\ \isavar{X}\ \isavar{kV}\ {\isasymLongrightarrow}\ \isaconst{gcalc{\isacharunderscore}{\kern0pt}accbiv}\ {\isacharparenleft}{\kern0pt}\isaconst{sri{\isacharunderscore}{\kern0pt}host{\isachardot}{\kern0pt}sgv{\isacharunderscore}{\kern0pt}entR}\ \isavar{E}\ \isavar{ar}\ \isavar{ante}\ \isavar{X}\ {\isacharparenleft}{\kern0pt}{\isasymlambda}{\isacharunderscore}{\kern0pt}\ {\isacharunderscore}{\kern0pt}{\isachardot}{\kern0pt}\ {\isacharbrackleft}{\kern0pt}{\isacharbrackright}{\kern0pt}{\isacharparenright}{\kern0pt}{\isacharparenright}{\kern0pt}\ \isaconst{vOp}}%
}%
\SNIP{SIGA-Paper-Statements:thm:sgv-lgen-hyp-holds+1-0}{%
\isakeywordONE{thm}\isamarkupfalse%
\ sgv{\isacharunderscore}{\kern0pt}lgen{\isacharunderscore}{\kern0pt}hyp{\isacharunderscore}{\kern0pt}holds%
\isanewline%
}%
\SNIP{SIGA-Paper-Statements:thm:sgv-lgen-hyp-holds+1-1}{%
\isa{\isaconst{sgv{\isacharunderscore}{\kern0pt}exG}\ \isavar{slt}\ \isavar{sR}\ \isavar{E}\ \isavar{ar}\ \isavar{lv}\ \isavar{ante}\ \isavar{X}\ \isavar{kV}\ {\isasymLongrightarrow}\ \isaconst{sgv{\isacharunderscore}{\kern0pt}lgen{\isacharunderscore}{\kern0pt}hyp}\ \isavar{slt}\ \isavar{sR}\ \isavar{E}\ \isavar{ar}\ \isavar{lv}\ \isavar{ante}\ \isavar{X}\ \isavar{kV}}%
}%
\SNIP{SIGA-Paper-Statements:context:sdt-tab+1-0}{%
\isakeywordONE{context}\isamarkupfalse%
\ sdt{\isacharunderscore}{\kern0pt}tab%
}%
\SNIP{SIGA-Paper-Statements:thm:sdt-I-tr+1-0}{%
\isakeywordONE{thm}\isamarkupfalse%
\ sdt{\isacharunderscore}{\kern0pt}I{\isacharunderscore}{\kern0pt}tr%
\isanewline%
}%
\SNIP{SIGA-Paper-Statements:thm:sdt-I-tr+1-1}{%
\isa{{\isasymlbrakk}\isaconst{sdt{\isacharunderscore}{\kern0pt}tab}\ \isavar{slt}\ \isavar{sR}\ \isavar{E}\ \isavar{ar}\ \isavar{lv}\ \isavar{ante}{\isacharsemicolon}{\kern0pt}\ \isaconst{gcalc}\ \isavar{ent}{\isacharsemicolon}{\kern0pt}\ \isaconst{sri{\isacharunderscore}{\kern0pt}tab{\isachardot}{\kern0pt}sdt{\isacharunderscore}{\kern0pt}decided}\ \isavar{E}\ \isavar{ar}\ \isavar{ante}\ \isavar{ent}{\isacharsemicolon}{\kern0pt}\ \isavar{k}\ {\isasymin}\ \isavar{E}{\isacharsemicolon}{\kern0pt}\ \isaconst{length}\ \isavar{ts}\ {\isacharequal}{\kern0pt}\ \isavar{ar}\ \isavar{k}{\isacharsemicolon}{\kern0pt}\ \isaconst{wftx}\ \isavar{E}\ {\isacharparenleft}{\kern0pt}\isaconst{sri{\isacharunderscore}{\kern0pt}F}\ \isavar{k}\ \isavar{ts}\ \isavar{b}{\isacharparenright}{\kern0pt}{\isacharsemicolon}{\kern0pt}\ {\isasymforall}\isabound{t}{\isasymin}\isaconst{set}\ \isavar{ts}{\isachardot}{\kern0pt}\ \isavar{ent}\ {\isacharparenleft}{\kern0pt}\isaconst{sri{\isacharunderscore}{\kern0pt}tab{\isachardot}{\kern0pt}sdt{\isacharunderscore}{\kern0pt}trS}\ \isavar{E}\ \isavar{ar}\ \isavar{ante}\ \isavar{{\isasymGamma}}{\isacharparenright}{\kern0pt}\ {\isacharparenleft}{\kern0pt}\isaconst{sri{\isacharunderscore}{\kern0pt}tab{\isachardot}{\kern0pt}sdt{\isacharunderscore}{\kern0pt}tr}\ \isavar{E}\ \isavar{ar}\ \isavar{ante}\ {\isacharparenleft}{\kern0pt}\isabound{t}\ \isactrlbold N{\isacharparenright}{\kern0pt}{\isacharparenright}{\kern0pt}{\isacharsemicolon}{\kern0pt}\ \isavar{ent}\ {\isacharparenleft}{\kern0pt}\isaconst{sri{\isacharunderscore}{\kern0pt}tab{\isachardot}{\kern0pt}sdt{\isacharunderscore}{\kern0pt}trS}\ \isavar{E}\ \isavar{ar}\ \isavar{ante}\ {\isacharparenleft}{\kern0pt}\isavar{ante}\ \isavar{k}\ \isavar{ts}\ {\isasymtriangleright}\ \isavar{{\isasymGamma}}{\isacharparenright}{\kern0pt}{\isacharparenright}{\kern0pt}\ {\isacharparenleft}{\kern0pt}\isaconst{sri{\isacharunderscore}{\kern0pt}tab{\isachardot}{\kern0pt}sdt{\isacharunderscore}{\kern0pt}tr}\ \isavar{E}\ \isavar{ar}\ \isavar{ante}\ \isavar{b}{\isacharparenright}{\kern0pt}{\isasymrbrakk}\ {\isasymLongrightarrow}\ \isavar{ent}\ {\isacharparenleft}{\kern0pt}\isaconst{sri{\isacharunderscore}{\kern0pt}tab{\isachardot}{\kern0pt}sdt{\isacharunderscore}{\kern0pt}trS}\ \isavar{E}\ \isavar{ar}\ \isavar{ante}\ \isavar{{\isasymGamma}}{\isacharparenright}{\kern0pt}\ {\isacharparenleft}{\kern0pt}\isaconst{sri{\isacharunderscore}{\kern0pt}tab{\isachardot}{\kern0pt}sdt{\isacharunderscore}{\kern0pt}tr}\ \isavar{E}\ \isavar{ar}\ \isavar{ante}\ {\isacharparenleft}{\kern0pt}\isaconst{sri{\isacharunderscore}{\kern0pt}F}\ \isavar{k}\ \isavar{ts}\ \isavar{b}{\isacharparenright}{\kern0pt}{\isacharparenright}{\kern0pt}}%
}%
\SNIP{SIGA-Paper-Statements:thm:sdt-E-tr+1-0}{%
\isakeywordONE{thm}\isamarkupfalse%
\ sdt{\isacharunderscore}{\kern0pt}E{\isacharunderscore}{\kern0pt}tr%
\isanewline%
}%
\SNIP{SIGA-Paper-Statements:thm:sdt-E-tr+1-1}{%
\isa{{\isasymlbrakk}\isaconst{sdt{\isacharunderscore}{\kern0pt}tab}\ \isavar{slt}\ \isavar{sR}\ \isavar{E}\ \isavar{ar}\ \isavar{lv}\ \isavar{ante}{\isacharsemicolon}{\kern0pt}\ \isaconst{gcalc}\ \isavar{ent}{\isacharsemicolon}{\kern0pt}\ \isavar{k}\ {\isasymin}\ \isavar{E}{\isacharsemicolon}{\kern0pt}\ \isaconst{length}\ \isavar{ts}\ {\isacharequal}{\kern0pt}\ \isavar{ar}\ \isavar{k}{\isacharsemicolon}{\kern0pt}\ \isaconst{wftx}\ \isavar{E}\ {\isacharparenleft}{\kern0pt}\isaconst{sri{\isacharunderscore}{\kern0pt}F}\ \isavar{k}\ \isavar{ts}\ \isavar{b}{\isacharparenright}{\kern0pt}{\isacharsemicolon}{\kern0pt}\ \isavar{ent}\ {\isacharparenleft}{\kern0pt}\isaconst{sri{\isacharunderscore}{\kern0pt}tab{\isachardot}{\kern0pt}sdt{\isacharunderscore}{\kern0pt}trS}\ \isavar{E}\ \isavar{ar}\ \isavar{ante}\ \isavar{{\isasymGamma}}{\isacharparenright}{\kern0pt}\ {\isacharparenleft}{\kern0pt}\isaconst{sri{\isacharunderscore}{\kern0pt}tab{\isachardot}{\kern0pt}sdt{\isacharunderscore}{\kern0pt}tr}\ \isavar{E}\ \isavar{ar}\ \isavar{ante}\ {\isacharparenleft}{\kern0pt}\isaconst{sri{\isacharunderscore}{\kern0pt}F}\ \isavar{k}\ \isavar{ts}\ \isavar{b}{\isacharparenright}{\kern0pt}{\isacharparenright}{\kern0pt}{\isacharsemicolon}{\kern0pt}\ \isavar{ent}\ {\isacharparenleft}{\kern0pt}\isaconst{sri{\isacharunderscore}{\kern0pt}tab{\isachardot}{\kern0pt}sdt{\isacharunderscore}{\kern0pt}trS}\ \isavar{E}\ \isavar{ar}\ \isavar{ante}\ \isavar{{\isasymGamma}}{\isacharparenright}{\kern0pt}\ {\isacharparenleft}{\kern0pt}\isaconst{sri{\isacharunderscore}{\kern0pt}tab{\isachardot}{\kern0pt}sdt{\isacharunderscore}{\kern0pt}tr}\ \isavar{E}\ \isavar{ar}\ \isavar{ante}\ {\isacharparenleft}{\kern0pt}\isavar{ante}\ \isavar{k}\ \isavar{ts}{\isacharparenright}{\kern0pt}{\isacharparenright}{\kern0pt}{\isasymrbrakk}\ {\isasymLongrightarrow}\ \isavar{ent}\ {\isacharparenleft}{\kern0pt}\isaconst{sri{\isacharunderscore}{\kern0pt}tab{\isachardot}{\kern0pt}sdt{\isacharunderscore}{\kern0pt}trS}\ \isavar{E}\ \isavar{ar}\ \isavar{ante}\ \isavar{{\isasymGamma}}{\isacharparenright}{\kern0pt}\ {\isacharparenleft}{\kern0pt}\isaconst{sri{\isacharunderscore}{\kern0pt}tab{\isachardot}{\kern0pt}sdt{\isacharunderscore}{\kern0pt}tr}\ \isavar{E}\ \isavar{ar}\ \isavar{ante}\ \isavar{b}{\isacharparenright}{\kern0pt}}%
}%
\SNIP{SIGA-Paper-Statements:thm:sdt-tr-posR+1-0}{%
\isakeywordONE{thm}\isamarkupfalse%
\ sdt{\isacharunderscore}{\kern0pt}tr{\isacharunderscore}{\kern0pt}posR%
\isanewline%
}%
\SNIP{SIGA-Paper-Statements:thm:sdt-tr-posR+1-1}{%
\isa{{\isasymlbrakk}\isaconst{sdt{\isacharunderscore}{\kern0pt}tab}\ \isavar{slt}\ \isavar{sR}\ \isavar{E}\ \isavar{ar}\ \isavar{lv}\ \isavar{ante}{\isacharsemicolon}{\kern0pt}\ \isaconst{sgf{\isacharunderscore}{\kern0pt}posR}\ \isavar{k}\ \isavar{t}{\isasymrbrakk}\ {\isasymLongrightarrow}\ \isaconst{sgf{\isacharunderscore}{\kern0pt}posR}\ \isavar{k}\ {\isacharparenleft}{\kern0pt}\isaconst{sri{\isacharunderscore}{\kern0pt}tab{\isachardot}{\kern0pt}sdt{\isacharunderscore}{\kern0pt}tr}\ \isavar{E}\ \isavar{ar}\ \isavar{ante}\ \isavar{t}{\isacharparenright}{\kern0pt}\isasep\isanewline
}%
\SNIP{SIGA-Paper-Statements:thm:sdt-tr-posR+1-2}{%
{\isasymlbrakk}\isaconst{sdt{\isacharunderscore}{\kern0pt}tab}\ \isavar{slt}\ \isavar{sR}\ \isavar{E}\ \isavar{ar}\ \isavar{lv}\ \isavar{ante}{\isacharsemicolon}{\kern0pt}\ \isaconst{sgf{\isacharunderscore}{\kern0pt}negR}\ \isavar{k}\ \isavar{t}{\isasymrbrakk}\ {\isasymLongrightarrow}\ \isaconst{sgf{\isacharunderscore}{\kern0pt}negR}\ \isavar{k}\ {\isacharparenleft}{\kern0pt}\isaconst{sri{\isacharunderscore}{\kern0pt}tab{\isachardot}{\kern0pt}sdt{\isacharunderscore}{\kern0pt}tr}\ \isavar{E}\ \isavar{ar}\ \isavar{ante}\ \isavar{t}{\isacharparenright}{\kern0pt}}%
}%
\SNIP{SIGA-Paper-Statements:context:sdt-host+1-0}{%
\isakeywordONE{context}\isamarkupfalse%
\ sdt{\isacharunderscore}{\kern0pt}host%
}%
\SNIP{SIGA-Paper-Statements:thm:sdt-embed+1-0}{%
\isakeywordONE{thm}\isamarkupfalse%
\ sdt{\isacharunderscore}{\kern0pt}embed%
\isanewline%
}%
\SNIP{SIGA-Paper-Statements:thm:sdt-embed+1-1}{%
\isa{{\isasymlbrakk}\isaconst{sdt{\isacharunderscore}{\kern0pt}host}\ \isavar{slt}\ \isavar{sR}\ \isavar{E}\ \isavar{ar}\ \isavar{lv}\ \isavar{ante}\ \isavar{X}{\isacharsemicolon}{\kern0pt}\ \isaconst{gcalc}\ \isavar{ent}{\isacharsemicolon}{\kern0pt}\ \isaconst{sri{\isacharunderscore}{\kern0pt}tab{\isachardot}{\kern0pt}sdt{\isacharunderscore}{\kern0pt}decided}\ \isavar{E}\ \isavar{ar}\ \isavar{ante}\ \isavar{ent}{\isacharsemicolon}{\kern0pt}\ {\isasymAnd}\isabound{P}\ \isabound{{\isasymGamma}}\ \isabound{c}{\isachardot}{\kern0pt}\ {\isasymlbrakk}\isavar{X}\ \isabound{P}\ \isabound{{\isasymGamma}}\ \isabound{c}{\isacharsemicolon}{\kern0pt}\ \isaconst{prf{\isacharunderscore}{\kern0pt}derives{\isachardot}{\kern0pt}valid}\ {\isacharparenleft}{\kern0pt}\isaconst{sri{\isacharunderscore}{\kern0pt}host{\isachardot}{\kern0pt}sri{\isacharunderscore}{\kern0pt}derives}\ \isavar{E}\ \isavar{ar}\ \isavar{ante}\ \isavar{X}\ \isavar{bnd}{\isacharparenright}{\kern0pt}\ \isabound{P}{\isacharsemicolon}{\kern0pt}\ {\isasymAnd}\isabound{{\isasymGamma}{\isacharprime}{\kern0pt}}\ \isabound{c{\isacharprime}{\kern0pt}}{\isachardot}{\kern0pt}\ \isabound{P}\ {\isasymC}{\isasymlbrakk}\isabound{{\isasymGamma}{\isacharprime}{\kern0pt}}\ {\isasymturnstile}\ \isabound{c{\isacharprime}{\kern0pt}}{\isasymrbrakk}\ {\isasymLongrightarrow}\ \isavar{ent}\ {\isacharparenleft}{\kern0pt}\isaconst{sri{\isacharunderscore}{\kern0pt}tab{\isachardot}{\kern0pt}sdt{\isacharunderscore}{\kern0pt}trS}\ \isavar{E}\ \isavar{ar}\ \isavar{ante}\ \isabound{{\isasymGamma}{\isacharprime}{\kern0pt}}{\isacharparenright}{\kern0pt}\ {\isacharparenleft}{\kern0pt}\isaconst{sri{\isacharunderscore}{\kern0pt}tab{\isachardot}{\kern0pt}sdt{\isacharunderscore}{\kern0pt}tr}\ \isavar{E}\ \isavar{ar}\ \isavar{ante}\ \isabound{c{\isacharprime}{\kern0pt}}{\isacharparenright}{\kern0pt}{\isasymrbrakk}\ {\isasymLongrightarrow}\ \isavar{ent}\ {\isacharparenleft}{\kern0pt}\isaconst{sri{\isacharunderscore}{\kern0pt}tab{\isachardot}{\kern0pt}sdt{\isacharunderscore}{\kern0pt}trS}\ \isavar{E}\ \isavar{ar}\ \isavar{ante}\ \isabound{{\isasymGamma}}{\isacharparenright}{\kern0pt}\ {\isacharparenleft}{\kern0pt}\isaconst{sri{\isacharunderscore}{\kern0pt}tab{\isachardot}{\kern0pt}sdt{\isacharunderscore}{\kern0pt}tr}\ \isavar{E}\ \isavar{ar}\ \isavar{ante}\ \isabound{c}{\isacharparenright}{\kern0pt}{\isacharsemicolon}{\kern0pt}\ \isaconst{prf{\isacharunderscore}{\kern0pt}derives{\isachardot}{\kern0pt}valid}\ {\isacharparenleft}{\kern0pt}\isaconst{sri{\isacharunderscore}{\kern0pt}host{\isachardot}{\kern0pt}sri{\isacharunderscore}{\kern0pt}derives}\ \isavar{E}\ \isavar{ar}\ \isavar{ante}\ \isavar{X}\ \isavar{bnd}{\isacharparenright}{\kern0pt}\ \isavar{P}{\isacharsemicolon}{\kern0pt}\ \isavar{P}\ {\isasymC}{\isasymlbrakk}\isavar{{\isasymGamma}}\ {\isasymturnstile}\ \isavar{c}{\isasymrbrakk}{\isasymrbrakk}\ {\isasymLongrightarrow}\ \isavar{ent}\ {\isacharparenleft}{\kern0pt}\isaconst{sri{\isacharunderscore}{\kern0pt}tab{\isachardot}{\kern0pt}sdt{\isacharunderscore}{\kern0pt}trS}\ \isavar{E}\ \isavar{ar}\ \isavar{ante}\ \isavar{{\isasymGamma}}{\isacharparenright}{\kern0pt}\ {\isacharparenleft}{\kern0pt}\isaconst{sri{\isacharunderscore}{\kern0pt}tab{\isachardot}{\kern0pt}sdt{\isacharunderscore}{\kern0pt}tr}\ \isavar{E}\ \isavar{ar}\ \isavar{ante}\ \isavar{c}{\isacharparenright}{\kern0pt}}%
}%
\SNIP{SIGA-Paper-Statements:context:sdt-hostR+3-0}{%
\isakeywordONE{context}\isamarkupfalse%
\ sdt{\isacharunderscore}{\kern0pt}hostR%
}%
\SNIP{SIGA-Paper-Statements:thm:sdt-embedR+1-0}{%
\isakeywordONE{thm}\isamarkupfalse%
\ sdt{\isacharunderscore}{\kern0pt}embedR%
\isanewline%
}%
\SNIP{SIGA-Paper-Statements:thm:sdt-embedR+1-1}{%
\isa{{\isasymlbrakk}\isaconst{sdt{\isacharunderscore}{\kern0pt}hostR}\ \isavar{slt}\ \isavar{sR}\ \isavar{E}\ \isavar{ar}\ \isavar{lv}\ \isavar{ante}{\isacharsemicolon}{\kern0pt}\ \isaconst{gcalc{\isacharunderscore}{\kern0pt}gfix}\ \isavar{ent}{\isacharsemicolon}{\kern0pt}\ \isaconst{sri{\isacharunderscore}{\kern0pt}tab{\isachardot}{\kern0pt}sdt{\isacharunderscore}{\kern0pt}decided}\ \isavar{E}\ \isavar{ar}\ \isavar{ante}\ \isavar{ent}{\isacharsemicolon}{\kern0pt}\ \isaconst{prf{\isacharunderscore}{\kern0pt}derives{\isachardot}{\kern0pt}entails}\ {\isacharparenleft}{\kern0pt}\isaconst{sri{\isacharunderscore}{\kern0pt}host{\isachardot}{\kern0pt}sri{\isacharunderscore}{\kern0pt}derives}\ \isavar{E}\ \isavar{ar}\ \isavar{ante}\ {\isacharparenleft}{\kern0pt}\isaconst{sri{\isacharunderscore}{\kern0pt}tab{\isachardot}{\kern0pt}sdt{\isacharunderscore}{\kern0pt}gfixR}\ \isavar{E}{\isacharparenright}{\kern0pt}\ \isavar{bnd}{\isacharparenright}{\kern0pt}\ \isavar{{\isasymGamma}}\ \isavar{c}{\isasymrbrakk}\ {\isasymLongrightarrow}\ \isavar{ent}\ {\isacharparenleft}{\kern0pt}\isaconst{sri{\isacharunderscore}{\kern0pt}tab{\isachardot}{\kern0pt}sdt{\isacharunderscore}{\kern0pt}trS}\ \isavar{E}\ \isavar{ar}\ \isavar{ante}\ \isavar{{\isasymGamma}}{\isacharparenright}{\kern0pt}\ {\isacharparenleft}{\kern0pt}\isaconst{sri{\isacharunderscore}{\kern0pt}tab{\isachardot}{\kern0pt}sdt{\isacharunderscore}{\kern0pt}tr}\ \isavar{E}\ \isavar{ar}\ \isavar{ante}\ \isavar{c}{\isacharparenright}{\kern0pt}}%
}%
\SNIP{SIGA-Paper-Statements:thm:sdt-embedR-langW+1-0}{%
\isakeywordONE{thm}\isamarkupfalse%
\ sdt{\isacharunderscore}{\kern0pt}embedR{\isacharunderscore}{\kern0pt}langW%
\isanewline%
}%
\SNIP{SIGA-Paper-Statements:thm:sdt-embedR-langW+1-1}{%
\isa{{\isasymlbrakk}\isaconst{sdt{\isacharunderscore}{\kern0pt}hostR}\ \isavar{slt}\ \isavar{sR}\ \isavar{E}\ \isavar{ar}\ \isavar{lv}\ \isavar{ante}{\isacharsemicolon}{\kern0pt}\ \isaconst{gcalc{\isacharunderscore}{\kern0pt}gfix}\ \isavar{ent}{\isacharsemicolon}{\kern0pt}\ \isaconst{sri{\isacharunderscore}{\kern0pt}tab{\isachardot}{\kern0pt}sdt{\isacharunderscore}{\kern0pt}decidedW}\ \isavar{E}\ \isavar{ar}\ \isavar{ante}\ \isavar{ent}{\isacharsemicolon}{\kern0pt}\ \isaconst{prf{\isacharunderscore}{\kern0pt}derives{\isachardot}{\kern0pt}entails}\ {\isacharparenleft}{\kern0pt}\isaconst{sri{\isacharunderscore}{\kern0pt}host{\isachardot}{\kern0pt}sri{\isacharunderscore}{\kern0pt}derives}\ \isavar{E}\ \isavar{ar}\ \isavar{ante}\ {\isacharparenleft}{\kern0pt}\isaconst{sri{\isacharunderscore}{\kern0pt}tab{\isachardot}{\kern0pt}sdt{\isacharunderscore}{\kern0pt}gfixR}\ \isavar{E}{\isacharparenright}{\kern0pt}\ \isavar{bnd}{\isacharparenright}{\kern0pt}\ \isavar{{\isasymGamma}}\ \isavar{c}{\isacharsemicolon}{\kern0pt}\ \isaconst{wfc}\ \isavar{{\isasymGamma}}{\isacharsemicolon}{\kern0pt}\ \isaconst{wft}\ \isavar{c}{\isasymrbrakk}\ {\isasymLongrightarrow}\ \isavar{ent}\ \isavar{{\isasymGamma}}\ \isavar{c}}%
}%
\SNIP{SIGA-Paper-Statements:thm:sdt-hostG+1-0}{%
\isakeywordONE{thm}\isamarkupfalse%
\ sdt{\isacharunderscore}{\kern0pt}hostG%
\isanewline%
}%
\SNIP{SIGA-Paper-Statements:thm:sdt-hostG+1-1}{%
\isa{\isaconst{sdt{\isacharunderscore}{\kern0pt}hostR}\ \isavar{slt}\ \isavar{sR}\ \isavar{E}\ \isavar{ar}\ \isavar{lv}\ \isavar{ante}\ {\isasymLongrightarrow}\ \isaconst{sgf{\isacharunderscore}{\kern0pt}hostG}\ \isavar{slt}\ \isavar{sR}\ \isavar{E}\ \isavar{ar}\ \isavar{lv}\ \isavar{ante}\ {\isacharparenleft}{\kern0pt}\isaconst{sri{\isacharunderscore}{\kern0pt}tab{\isachardot}{\kern0pt}sdt{\isacharunderscore}{\kern0pt}gfixR}\ \isavar{E}{\isacharparenright}{\kern0pt}\ \isavar{bnd}}%
}%
\SNIP{SIGA-Paper-Statements:context:gcalc-accbiv+1-0}{%
\isakeywordONE{context}\isamarkupfalse%
\ gcalc{\isacharunderscore}{\kern0pt}accbiv%
}%
\SNIP{SIGA-Paper-Statements:thm:sdq-acc-B+1-0}{%
\isakeywordONE{thm}\isamarkupfalse%
\ sdq{\isacharunderscore}{\kern0pt}acc{\isacharunderscore}{\kern0pt}B%
\isanewline%
}%
\SNIP{SIGA-Paper-Statements:thm:sdq-acc-B+1-1}{%
\isa{{\isasymlbrakk}\isaconst{gcalc{\isacharunderscore}{\kern0pt}accbiv}\ \isavar{ent}\ \isavar{R}{\isacharsemicolon}{\kern0pt}\ \isaconst{wfc}\ \isavar{{\isasymDelta}}{\isacharsemicolon}{\kern0pt}\ \isavar{ent}\ \isavar{{\isasymDelta}}\ {\isacharparenleft}{\kern0pt}\isavar{d}\ \isactrlbold N{\isacharparenright}{\kern0pt}{\isacharsemicolon}{\kern0pt}\ \isaconst{wft}\ \isavar{R}{\isasymrbrakk}\ {\isasymLongrightarrow}\ \isavar{ent}\ \isavar{{\isasymDelta}}\ {\isacharparenleft}{\kern0pt}\isaconst{rga{\isachardot}{\kern0pt}trmAcc}\ \isavar{R}\ \isactrlbold {\isasymcdot}\ \isavar{d}\ \isactrlbold B{\isacharparenright}{\kern0pt}}%
}%
\SNIP{SIGA-Paper-Statements:context:sds-host+3-0}{%
\isakeywordONE{context}\isamarkupfalse%
\ sds{\isacharunderscore}{\kern0pt}host%
}%
\SNIP{SIGA-Paper-Statements:thm:sds-into+1-0}{%
\isakeywordONE{thm}\isamarkupfalse%
\ sds{\isacharunderscore}{\kern0pt}into%
\isanewline%
}%
\SNIP{SIGA-Paper-Statements:thm:sds-into+1-1}{%
\isa{{\isasymlbrakk}\isaconst{sds{\isacharunderscore}{\kern0pt}host}\ \isavar{slt}\ \isavar{sR}\ \isavar{E}\ \isavar{ar}\ \isavar{lv}\ \isavar{ante}{\isacharsemicolon}{\kern0pt}\ \isaconst{gcalc{\isacharunderscore}{\kern0pt}gfix}\ \isavar{ent}{\isacharsemicolon}{\kern0pt}\ \isaconst{sri{\isacharunderscore}{\kern0pt}tab{\isachardot}{\kern0pt}sdt{\isacharunderscore}{\kern0pt}decided}\ \isavar{E}\ \isavar{ar}\ \isavar{ante}\ \isavar{ent}{\isacharsemicolon}{\kern0pt}\ \isaconst{prf{\isacharunderscore}{\kern0pt}derives{\isachardot}{\kern0pt}valid}\ {\isacharparenleft}{\kern0pt}\isaconst{sds{\isacharunderscore}{\kern0pt}host{\isachardot}{\kern0pt}sds{\isacharunderscore}{\kern0pt}derives}\ \isavar{E}\ \isavar{ar}\ \isavar{ante}\ \isavar{bnd}{\isacharparenright}{\kern0pt}\ \isavar{P}{\isacharsemicolon}{\kern0pt}\ \isavar{P}\ {\isasymC}{\isasymlbrakk}\isavar{H}\ {\isasymturnstile}\ \isavar{c}{\isasymrbrakk}{\isasymrbrakk}\ {\isasymLongrightarrow}\ \isavar{ent}\ {\isacharparenleft}{\kern0pt}\isaconst{sri{\isacharunderscore}{\kern0pt}tab{\isachardot}{\kern0pt}sds{\isacharunderscore}{\kern0pt}nS}\ \isavar{E}\ \isavar{ar}\ \isavar{ante}\ \isavar{H}{\isacharparenright}{\kern0pt}\ {\isacharparenleft}{\kern0pt}\isaconst{sri{\isacharunderscore}{\kern0pt}tab{\isachardot}{\kern0pt}sds{\isacharunderscore}{\kern0pt}N}\ \isavar{E}\ \isavar{ar}\ \isavar{ante}\ \isavar{c}\ {\isacharbrackleft}{\kern0pt}{\isacharbrackright}{\kern0pt}{\isacharparenright}{\kern0pt}}%
}%
\SNIP{SIGA-Paper-Statements:thm:sds-langW+1-0}{%
\isakeywordONE{thm}\isamarkupfalse%
\ sds{\isacharunderscore}{\kern0pt}langW%
\isanewline%
}%
\SNIP{SIGA-Paper-Statements:thm:sds-langW+1-1}{%
\isa{{\isasymlbrakk}\isaconst{sds{\isacharunderscore}{\kern0pt}host}\ \isavar{slt}\ \isavar{sR}\ \isavar{E}\ \isavar{ar}\ \isavar{lv}\ \isavar{ante}{\isacharsemicolon}{\kern0pt}\ \isaconst{gcalc{\isacharunderscore}{\kern0pt}gfix}\ \isavar{ent}{\isacharsemicolon}{\kern0pt}\ \isaconst{sri{\isacharunderscore}{\kern0pt}tab{\isachardot}{\kern0pt}sdt{\isacharunderscore}{\kern0pt}decidedW}\ \isavar{E}\ \isavar{ar}\ \isavar{ante}\ \isavar{ent}{\isacharsemicolon}{\kern0pt}\ \isaconst{prf{\isacharunderscore}{\kern0pt}derives{\isachardot}{\kern0pt}valid}\ {\isacharparenleft}{\kern0pt}\isaconst{sds{\isacharunderscore}{\kern0pt}host{\isachardot}{\kern0pt}sds{\isacharunderscore}{\kern0pt}derives}\ \isavar{E}\ \isavar{ar}\ \isavar{ante}\ \isavar{bnd}{\isacharparenright}{\kern0pt}\ \isavar{P}{\isacharsemicolon}{\kern0pt}\ \isavar{P}\ {\isasymC}{\isasymlbrakk}\isavar{{\isasymGamma}}\ {\isasymturnstile}\ \isavar{c}{\isasymrbrakk}{\isacharsemicolon}{\kern0pt}\ \isaconst{wfc}\ \isavar{{\isasymGamma}}{\isacharsemicolon}{\kern0pt}\ \isaconst{wft}\ \isavar{c}{\isasymrbrakk}\ {\isasymLongrightarrow}\ \isavar{ent}\ \isavar{{\isasymGamma}}\ \isavar{c}}%
}%
\SNIP{SIGA-Paper-Statements:thm:sds-iga-incl+1-0}{%
\isakeywordONE{thm}\isamarkupfalse%
\ sds{\isacharunderscore}{\kern0pt}iga{\isacharunderscore}{\kern0pt}incl%
\isanewline%
}%
\SNIP{SIGA-Paper-Statements:thm:sds-iga-incl+1-1}{%
\isa{{\isasymlbrakk}\isaconst{sds{\isacharunderscore}{\kern0pt}host}\ \isavar{slt}\ \isavar{sR}\ \isavar{E}\ \isavar{ar}\ \isavar{lv}\ \isavar{ante}{\isacharsemicolon}{\kern0pt}\ \isaconst{prf{\isacharunderscore}{\kern0pt}derives{\isachardot}{\kern0pt}entails}\ \isaconst{gi{\isachardot}{\kern0pt}derives}\ \isavar{{\isasymGamma}}\ \isavar{c}{\isacharsemicolon}{\kern0pt}\ \isaconst{sri{\isacharunderscore}{\kern0pt}tab{\isachardot}{\kern0pt}sds{\isacharunderscore}{\kern0pt}satS}\ \isavar{E}\ \isavar{ar}\ \isavar{{\isasymGamma}}{\isasymrbrakk}\ {\isasymLongrightarrow}\ \isaconst{prf{\isacharunderscore}{\kern0pt}derives{\isachardot}{\kern0pt}entails}\ {\isacharparenleft}{\kern0pt}\isaconst{sds{\isacharunderscore}{\kern0pt}host{\isachardot}{\kern0pt}sds{\isacharunderscore}{\kern0pt}derives}\ \isavar{E}\ \isavar{ar}\ \isavar{ante}\ \isavar{bnd}{\isacharparenright}{\kern0pt}\ \isavar{{\isasymGamma}}\ \isavar{c}}%
}%
\SNIP{SIGA-Paper-Statements:thm:sds-entR-gcalc-gfix+1-0}{%
\isakeywordONE{thm}\isamarkupfalse%
\ sds{\isacharunderscore}{\kern0pt}entR{\isacharunderscore}{\kern0pt}gcalc{\isacharunderscore}{\kern0pt}gfix%
\isanewline%
}%
\SNIP{SIGA-Paper-Statements:thm:sds-entR-gcalc-gfix+1-1}{%
\isa{\isaconst{sds{\isacharunderscore}{\kern0pt}host}\ \isavar{slt}\ \isavar{sR}\ \isavar{E}\ \isavar{ar}\ \isavar{lv}\ \isavar{ante}\ {\isasymLongrightarrow}\ \isaconst{gcalc{\isacharunderscore}{\kern0pt}gfix}\ {\isacharparenleft}{\kern0pt}\isaconst{sds{\isacharunderscore}{\kern0pt}host{\isachardot}{\kern0pt}sds{\isacharunderscore}{\kern0pt}entR}\ \isavar{E}\ \isavar{ar}\ \isavar{ante}\ \isavar{bnd}{\isacharparenright}{\kern0pt}}%
}%
\SNIP{SIGA-Paper-Statements:thm:sds-full-split+1-0}{%
\isakeywordONE{thm}\isamarkupfalse%
\ sds{\isacharunderscore}{\kern0pt}full{\isacharunderscore}{\kern0pt}split%
\isanewline%
}%
\SNIP{SIGA-Paper-Statements:thm:sds-full-split+1-1}{%
\isa{{\isasymlbrakk}\isaconst{sds{\isacharunderscore}{\kern0pt}host}\ \isavar{slt}\ \isavar{sR}\ \isavar{E}\ \isavar{ar}\ \isavar{lv}\ \isavar{ante}{\isacharsemicolon}{\kern0pt}\ \isaconst{sri{\isacharunderscore}{\kern0pt}host{\isachardot}{\kern0pt}sri{\isacharunderscore}{\kern0pt}derives}\ \isavar{E}\ \isavar{ar}\ \isavar{ante}\ {\isacharparenleft}{\kern0pt}\isaconst{sri{\isacharunderscore}{\kern0pt}tab{\isachardot}{\kern0pt}sgf{\isacharunderscore}{\kern0pt}gfix}\ \isavar{E}\ \isavar{ar}{\isacharparenright}{\kern0pt}\ \isavar{bnd}\ \isavar{P}\ \isavar{{\isasymGamma}}\ \isavar{c}{\isasymrbrakk}\ {\isasymLongrightarrow}\ \isaconst{sds{\isacharunderscore}{\kern0pt}host{\isachardot}{\kern0pt}sds{\isacharunderscore}{\kern0pt}derivesR}\ \isavar{E}\ \isavar{ar}\ \isavar{ante}\ \isavar{bnd}\ \isavar{P}\ \isavar{{\isasymGamma}}\ \isavar{c}\ {\isasymor}\ \isaconst{sri{\isacharunderscore}{\kern0pt}tab{\isachardot}{\kern0pt}sds{\isacharunderscore}{\kern0pt}usub}\ \isavar{E}\ \isavar{ar}\ \isavar{P}\ \isavar{{\isasymGamma}}\ \isavar{c}}%
}%
\SNIP{SIGA-Paper-Statements:thm:sds-full-list+1-0}{%
\isakeywordONE{thm}\isamarkupfalse%
\ sds{\isacharunderscore}{\kern0pt}full{\isacharunderscore}{\kern0pt}list%
\isanewline%
}%
\SNIP{SIGA-Paper-Statements:thm:sds-full-list+1-1}{%
\isa{{\isasymlbrakk}\isaconst{sds{\isacharunderscore}{\kern0pt}host}\ \isavar{slt}\ \isavar{sR}\ \isavar{E}\ \isavar{ar}\ \isavar{lv}\ \isavar{ante}{\isacharsemicolon}{\kern0pt}\ \isaconst{prf{\isacharunderscore}{\kern0pt}derives{\isachardot}{\kern0pt}valid}\ {\isacharparenleft}{\kern0pt}\isaconst{sri{\isacharunderscore}{\kern0pt}host{\isachardot}{\kern0pt}sri{\isacharunderscore}{\kern0pt}derives}\ \isavar{E}\ \isavar{ar}\ \isavar{ante}\ {\isacharparenleft}{\kern0pt}\isaconst{sri{\isacharunderscore}{\kern0pt}tab{\isachardot}{\kern0pt}sgf{\isacharunderscore}{\kern0pt}gfix}\ \isavar{E}\ \isavar{ar}{\isacharparenright}{\kern0pt}\ \isavar{bnd}{\isacharparenright}{\kern0pt}\ \isavar{P}{\isasymrbrakk}\ {\isasymLongrightarrow}\ \isaconst{prf{\isacharunderscore}{\kern0pt}derives{\isachardot}{\kern0pt}valid}\ {\isacharparenleft}{\kern0pt}\isaconst{sds{\isacharunderscore}{\kern0pt}host{\isachardot}{\kern0pt}sds{\isacharunderscore}{\kern0pt}derivesR}\ \isavar{E}\ \isavar{ar}\ \isavar{ante}\ \isavar{bnd}{\isacharparenright}{\kern0pt}\ \isavar{P}\ {\isasymor}\ {\isacharparenleft}{\kern0pt}{\isasymexists}\isabound{P{\isadigit{1}}}\ \isabound{H}\ \isabound{d}\ \isabound{P{\isadigit{2}}}{\isachardot}{\kern0pt}\ \isavar{P}\ {\isacharequal}{\kern0pt}\ \isabound{P{\isadigit{1}}}\ {\isacharat}{\kern0pt}\ {\isacharparenleft}{\kern0pt}\isabound{H}{\isacharcomma}{\kern0pt}\ \isabound{d}{\isacharparenright}{\kern0pt}\ {\isacharhash}{\kern0pt}\ \isabound{P{\isadigit{2}}}\ {\isasymand}\ \isaconst{sri{\isacharunderscore}{\kern0pt}tab{\isachardot}{\kern0pt}sds{\isacharunderscore}{\kern0pt}usub}\ \isavar{E}\ \isavar{ar}\ \isabound{P{\isadigit{2}}}\ \isabound{H}\ \isabound{d}\ {\isasymand}\ {\isasymnot}\ \isaconst{sds{\isacharunderscore}{\kern0pt}host{\isachardot}{\kern0pt}sds{\isacharunderscore}{\kern0pt}derivesR}\ \isavar{E}\ \isavar{ar}\ \isavar{ante}\ \isavar{bnd}\ \isabound{P{\isadigit{2}}}\ \isabound{H}\ \isabound{d}{\isacharparenright}{\kern0pt}}%
}%
\SNIP{SIGA-Paper-Statements:thm:sds-valid-of-R+1-0}{%
\isakeywordONE{thm}\isamarkupfalse%
\ sds{\isacharunderscore}{\kern0pt}valid{\isacharunderscore}{\kern0pt}of{\isacharunderscore}{\kern0pt}R%
\isanewline%
}%
\SNIP{SIGA-Paper-Statements:thm:sds-valid-of-R+1-1}{%
\isa{{\isasymlbrakk}\isaconst{sds{\isacharunderscore}{\kern0pt}host}\ \isavar{slt}\ \isavar{sR}\ \isavar{E}\ \isavar{ar}\ \isavar{lv}\ \isavar{ante}{\isacharsemicolon}{\kern0pt}\ \isaconst{prf{\isacharunderscore}{\kern0pt}derives{\isachardot}{\kern0pt}valid}\ {\isacharparenleft}{\kern0pt}\isaconst{sds{\isacharunderscore}{\kern0pt}host{\isachardot}{\kern0pt}sds{\isacharunderscore}{\kern0pt}derivesR}\ \isavar{E}\ \isavar{ar}\ \isavar{ante}\ \isavar{bnd}{\isacharparenright}{\kern0pt}\ \isavar{P}{\isacharsemicolon}{\kern0pt}\ {\isasymforall}\isabound{{\isasymGamma}}\ \isabound{c}{\isachardot}{\kern0pt}\ \isavar{P}\ {\isasymC}{\isasymlbrakk}\isabound{{\isasymGamma}}\ {\isasymturnstile}\ \isabound{c}{\isasymrbrakk}\ {\isasymlongrightarrow}\ \isaconst{sri{\isacharunderscore}{\kern0pt}tab{\isachardot}{\kern0pt}sds{\isacharunderscore}{\kern0pt}satS}\ \isavar{E}\ \isavar{ar}\ \isabound{{\isasymGamma}}\ {\isasymand}\ \isaconst{sri{\isacharunderscore}{\kern0pt}tab{\isachardot}{\kern0pt}sds{\isacharunderscore}{\kern0pt}satA}\ \isavar{E}\ \isavar{ar}\ \isabound{c}\ {\isadigit{0}}{\isasymrbrakk}\ {\isasymLongrightarrow}\ \isaconst{prf{\isacharunderscore}{\kern0pt}derives{\isachardot}{\kern0pt}valid}\ {\isacharparenleft}{\kern0pt}\isaconst{sds{\isacharunderscore}{\kern0pt}host{\isachardot}{\kern0pt}sds{\isacharunderscore}{\kern0pt}derives}\ \isavar{E}\ \isavar{ar}\ \isavar{ante}\ \isavar{bnd}{\isacharparenright}{\kern0pt}\ \isavar{P}}%
}%
\SNIP{SIGA-Paper-Statements:thm:sds-localizeW+1-0}{%
\isakeywordONE{thm}\isamarkupfalse%
\ sds{\isacharunderscore}{\kern0pt}localizeW%
\isanewline%
}%
\SNIP{SIGA-Paper-Statements:thm:sds-localizeW+1-1}{%
\isa{{\isasymlbrakk}\isaconst{sds{\isacharunderscore}{\kern0pt}host}\ \isavar{slt}\ \isavar{sR}\ \isavar{E}\ \isavar{ar}\ \isavar{lv}\ \isavar{ante}{\isacharsemicolon}{\kern0pt}\ \isaconst{gcalc{\isacharunderscore}{\kern0pt}gfix}\ \isavar{ent}{\isacharsemicolon}{\kern0pt}\ \isaconst{sri{\isacharunderscore}{\kern0pt}tab{\isachardot}{\kern0pt}sdt{\isacharunderscore}{\kern0pt}decidedW}\ \isavar{E}\ \isavar{ar}\ \isavar{ante}\ \isavar{ent}{\isacharsemicolon}{\kern0pt}\ \isaconst{prf{\isacharunderscore}{\kern0pt}derives{\isachardot}{\kern0pt}valid}\ {\isacharparenleft}{\kern0pt}\isaconst{sri{\isacharunderscore}{\kern0pt}host{\isachardot}{\kern0pt}sri{\isacharunderscore}{\kern0pt}derives}\ \isavar{E}\ \isavar{ar}\ \isavar{ante}\ {\isacharparenleft}{\kern0pt}\isaconst{sri{\isacharunderscore}{\kern0pt}tab{\isachardot}{\kern0pt}sgf{\isacharunderscore}{\kern0pt}gfix}\ \isavar{E}\ \isavar{ar}{\isacharparenright}{\kern0pt}\ \isavar{bnd}{\isacharparenright}{\kern0pt}\ \isavar{P}{\isacharsemicolon}{\kern0pt}\ \isavar{P}\ {\isasymC}{\isasymlbrakk}\isavar{{\isasymGamma}}\ {\isasymturnstile}\ \isavar{c}{\isasymrbrakk}{\isacharsemicolon}{\kern0pt}\ \isaconst{wfc}\ \isavar{{\isasymGamma}}{\isacharsemicolon}{\kern0pt}\ \isaconst{wft}\ \isavar{c}{\isacharsemicolon}{\kern0pt}\ {\isasymnot}\ \isavar{ent}\ \isavar{{\isasymGamma}}\ \isavar{c}{\isasymrbrakk}\ {\isasymLongrightarrow}\ {\isacharparenleft}{\kern0pt}{\isasymexists}\isabound{{\isasymGamma}{\isacharprime}{\kern0pt}}\ \isabound{c{\isacharprime}{\kern0pt}}{\isachardot}{\kern0pt}\ \isavar{P}\ {\isasymC}{\isasymlbrakk}\isabound{{\isasymGamma}{\isacharprime}{\kern0pt}}\ {\isasymturnstile}\ \isabound{c{\isacharprime}{\kern0pt}}{\isasymrbrakk}\ {\isasymand}\ {\isacharparenleft}{\kern0pt}{\isasymnot}\ \isaconst{sri{\isacharunderscore}{\kern0pt}tab{\isachardot}{\kern0pt}sds{\isacharunderscore}{\kern0pt}satS}\ \isavar{E}\ \isavar{ar}\ \isabound{{\isasymGamma}{\isacharprime}{\kern0pt}}\ {\isasymor}\ {\isasymnot}\ \isaconst{sri{\isacharunderscore}{\kern0pt}tab{\isachardot}{\kern0pt}sds{\isacharunderscore}{\kern0pt}satA}\ \isavar{E}\ \isavar{ar}\ \isabound{c{\isacharprime}{\kern0pt}}\ {\isadigit{0}}{\isacharparenright}{\kern0pt}{\isacharparenright}{\kern0pt}\ {\isasymor}\ {\isacharparenleft}{\kern0pt}{\isasymexists}\isabound{P{\isadigit{1}}}\ \isabound{H}\ \isabound{d}\ \isabound{P{\isadigit{2}}}{\isachardot}{\kern0pt}\ \isavar{P}\ {\isacharequal}{\kern0pt}\ \isabound{P{\isadigit{1}}}\ {\isacharat}{\kern0pt}\ {\isacharparenleft}{\kern0pt}\isabound{H}{\isacharcomma}{\kern0pt}\ \isabound{d}{\isacharparenright}{\kern0pt}\ {\isacharhash}{\kern0pt}\ \isabound{P{\isadigit{2}}}\ {\isasymand}\ \isaconst{sri{\isacharunderscore}{\kern0pt}tab{\isachardot}{\kern0pt}sds{\isacharunderscore}{\kern0pt}usub}\ \isavar{E}\ \isavar{ar}\ \isabound{P{\isadigit{2}}}\ \isabound{H}\ \isabound{d}\ {\isasymand}\ {\isasymnot}\ \isaconst{sds{\isacharunderscore}{\kern0pt}host{\isachardot}{\kern0pt}sds{\isacharunderscore}{\kern0pt}derivesR}\ \isavar{E}\ \isavar{ar}\ \isavar{ante}\ \isavar{bnd}\ \isabound{P{\isadigit{2}}}\ \isabound{H}\ \isabound{d}{\isacharparenright}{\kern0pt}}%
}%
\SNIP{SIGA-Paper-Statements:context:sds-pex+1-0}{%
\isakeywordONE{context}\isamarkupfalse%
\ sds{\isacharunderscore}{\kern0pt}pex%
}%
\SNIP{SIGA-Paper-Statements:thm:sds-pex-ctl+1-0}{%
\isakeywordONE{thm}\isamarkupfalse%
\ sds{\isacharunderscore}{\kern0pt}pex{\isacharunderscore}{\kern0pt}ctl%
\isanewline%
}%
\SNIP{SIGA-Paper-Statements:thm:sds-pex-ctl+1-1}{%
\isa{\isaconst{sds{\isacharunderscore}{\kern0pt}pex}\ \isavar{slt}\ \isavar{sR}\ \isavar{E}\ \isavar{ar}\ \isavar{lv}\ \isavar{ante}\ \isavar{k{\isadigit{0}}{\isachardot}{\kern0pt}{\isadigit{0}}}\ {\isasymLongrightarrow}\ {\isasymexists}\isabound{P}{\isachardot}{\kern0pt}\ \isaconst{prf{\isacharunderscore}{\kern0pt}derives{\isachardot}{\kern0pt}valid}\ {\isacharparenleft}{\kern0pt}\isaconst{sds{\isacharunderscore}{\kern0pt}host{\isachardot}{\kern0pt}sds{\isacharunderscore}{\kern0pt}derives}\ \isavar{E}\ \isavar{ar}\ \isavar{ante}\ {\isacharparenleft}{\kern0pt}{\isasymlambda}{\isacharunderscore}{\kern0pt}\ {\isacharunderscore}{\kern0pt}{\isachardot}{\kern0pt}\ {\isacharbrackleft}{\kern0pt}{\isacharbrackright}{\kern0pt}{\isacharparenright}{\kern0pt}{\isacharparenright}{\kern0pt}\ {\isacharparenleft}{\kern0pt}{\isacharparenleft}{\kern0pt}{\isacharbraceleft}{\kern0pt}{\isacharbar}{\kern0pt}{\isacharbar}{\kern0pt}{\isacharbraceright}{\kern0pt}{\isacharcomma}{\kern0pt}\ \isactrlbold {\isasymnot}\isactrlbold {\isadigit{0}}\ \isactrlbold {\isacharequal}{\kern0pt}\ \isactrlbold S\ \isactrlbold {\isadigit{0}}{\isacharparenright}{\kern0pt}\ {\isacharhash}{\kern0pt}\ \isabound{P}{\isacharparenright}{\kern0pt}\ {\isasymand}\ \isabound{P}\ {\isasymC}{\isasymlbrakk}{\isacharbraceleft}{\kern0pt}{\isacharbar}{\kern0pt}{\isacharbar}{\kern0pt}{\isacharbraceright}{\kern0pt}\ {\isasymturnstile}\ \isaconst{sgf{\isacharunderscore}{\kern0pt}Gfix}\ {\isacharparenleft}{\kern0pt}\isaconst{sgf{\isacharunderscore}{\kern0pt}ex{\isachardot}{\kern0pt}sgf{\isacharunderscore}{\kern0pt}accPhi}\ \isavar{k{\isadigit{0}}{\isachardot}{\kern0pt}{\isadigit{0}}}{\isacharparenright}{\kern0pt}\ \isactrlbold {\isasymcdot}\ \isactrlbold {\isadigit{0}}{\isasymrbrakk}\ {\isasymand}\ \isabound{P}\ {\isasymC}{\isasymlbrakk}{\isacharbraceleft}{\kern0pt}{\isacharbar}{\kern0pt}\isactrlbold v\isactrlsub {\isadigit{0}}\ \isactrlbold N{\isacharcomma}{\kern0pt}\ \isaconst{bsub}\ \isactrlbold v\isactrlsub {\isadigit{0}}\ {\isacharparenleft}{\kern0pt}\isaconst{sgf{\isacharunderscore}{\kern0pt}asub}\ {\isacharparenleft}{\kern0pt}\isactrlbold {\isasymlambda}\isaconst{sgf{\isacharunderscore}{\kern0pt}accC}{\isacharparenright}{\kern0pt}\ {\isacharparenleft}{\kern0pt}\isaconst{sgf{\isacharunderscore}{\kern0pt}ex{\isachardot}{\kern0pt}sgf{\isacharunderscore}{\kern0pt}accPhi}\ \isavar{k{\isadigit{0}}{\isachardot}{\kern0pt}{\isadigit{0}}}{\isacharparenright}{\kern0pt}{\isacharparenright}{\kern0pt}{\isacharbar}{\kern0pt}{\isacharbraceright}{\kern0pt}\ {\isasymturnstile}\ \isaconst{bsub}\ \isactrlbold v\isactrlsub {\isadigit{0}}\ \isaconst{sgf{\isacharunderscore}{\kern0pt}accC}{\isasymrbrakk}\ {\isasymand}\ \isabound{P}\ {\isasymC}{\isasymlbrakk}{\isacharbraceleft}{\kern0pt}{\isacharbar}{\kern0pt}{\isacharbar}{\kern0pt}{\isacharbraceright}{\kern0pt}\ {\isasymturnstile}\ \isactrlbold {\isadigit{0}}\ \isactrlbold N{\isasymrbrakk}\ {\isasymand}\ \isaconst{sri{\isacharunderscore}{\kern0pt}tab{\isachardot}{\kern0pt}sgf{\isacharunderscore}{\kern0pt}gfix}\ \isavar{E}\ \isavar{ar}\ \isabound{P}\ {\isacharbraceleft}{\kern0pt}{\isacharbar}{\kern0pt}{\isacharbar}{\kern0pt}{\isacharbraceright}{\kern0pt}\ {\isacharparenleft}{\kern0pt}\isactrlbold {\isasymnot}\isactrlbold {\isadigit{0}}\ \isactrlbold {\isacharequal}{\kern0pt}\ \isactrlbold S\ \isactrlbold {\isadigit{0}}{\isacharparenright}{\kern0pt}}%
}%
\SNIP{SIGA-Paper-Statements:context:c3-exG+3-0}{%
\isakeywordONE{context}\isamarkupfalse%
\ c{\isadigit{3}}{\isacharunderscore}{\kern0pt}exG%
}%
\SNIP{SIGA-Paper-Statements:thm:c3-fold+1-0}{%
\isakeywordONE{thm}\isamarkupfalse%
\ c{\isadigit{3}}{\isacharunderscore}{\kern0pt}fold%
\isanewline%
}%
\SNIP{SIGA-Paper-Statements:thm:c3-fold+1-1}{%
\isa{{\isasymlbrakk}\isaconst{c{\isadigit{3}}{\isacharunderscore}{\kern0pt}exG}\ \isavar{slt}\ \isavar{sR}\ \isavar{E}\ \isavar{ar}\ \isavar{lv}\ \isavar{ante}\ \isavar{X}\ \isavar{kU}\ \isavar{kH}{\isacharsemicolon}{\kern0pt}\ \isaconst{c{\isadigit{3}}{\isacharunderscore}{\kern0pt}exG{\isachardot}{\kern0pt}c{\isadigit{3}}Snd}\ \isavar{E}\ \isavar{ar}\ \isavar{ante}\ \isavar{X}\ \isavar{kH}\ \isavar{Dt}\ \isavar{Dt}{\isacharsemicolon}{\kern0pt}\ \isaconst{wfcW}\ {\isacharparenleft}{\kern0pt}\isaconst{wftx}\ \isavar{E}{\isacharparenright}{\kern0pt}\ \isavar{{\isasymGamma}}{\isacharsemicolon}{\kern0pt}\ \isaconst{sri{\isacharunderscore}{\kern0pt}host{\isachardot}{\kern0pt}sgv{\isacharunderscore}{\kern0pt}entR}\ \isavar{E}\ \isavar{ar}\ \isavar{ante}\ \isavar{X}\ {\isacharparenleft}{\kern0pt}{\isasymlambda}{\isacharunderscore}{\kern0pt}\ {\isacharunderscore}{\kern0pt}{\isachardot}{\kern0pt}\ {\isacharbrackleft}{\kern0pt}{\isacharbrackright}{\kern0pt}{\isacharparenright}{\kern0pt}\ \isavar{{\isasymGamma}}\ {\isacharparenleft}{\kern0pt}\isavar{x}\ \isactrlbold N{\isacharparenright}{\kern0pt}{\isasymrbrakk}\ {\isasymLongrightarrow}\ \isaconst{prf{\isacharunderscore}{\kern0pt}derives{\isachardot}{\kern0pt}entails}\ {\isacharparenleft}{\kern0pt}\isaconst{sri{\isacharunderscore}{\kern0pt}host{\isachardot}{\kern0pt}sri{\isacharunderscore}{\kern0pt}derives}\ \isavar{E}\ \isavar{ar}\ \isavar{ante}\ \isavar{X}\ {\isacharparenleft}{\kern0pt}{\isasymlambda}{\isacharunderscore}{\kern0pt}\ {\isacharunderscore}{\kern0pt}{\isachardot}{\kern0pt}\ {\isacharbrackleft}{\kern0pt}{\isacharbrackright}{\kern0pt}{\isacharparenright}{\kern0pt}{\isacharparenright}{\kern0pt}\ \isavar{{\isasymGamma}}\ {\isacharparenleft}{\kern0pt}\isaconst{cmp}\ {\isacharparenleft}{\kern0pt}\isaconst{validChkD}\ \isavar{Dt}{\isacharparenright}{\kern0pt}\ \isactrlbold {\isasymcdot}\ \isavar{x}\ \isactrlbold {\isasymcdot}\ \isavar{x}\ \isactrlbold {\isacharequal}{\kern0pt}\ \isactrlbold n\isaconst{Suc}\ {\isadigit{0}}\ \isactrlbold {\isasymlongrightarrow}\ \isaconst{c{\isadigit{3}}{\isacharunderscore}{\kern0pt}exG{\isachardot}{\kern0pt}c{\isadigit{3}}AllT}\ \isavar{kH}\ \isavar{x}{\isacharparenright}{\kern0pt}}%
}%
\SNIP{SIGA-Paper-Statements:thm:c3-ConIGA-of-fold+1-0}{%
\isakeywordONE{thm}\isamarkupfalse%
\ c{\isadigit{3}}{\isacharunderscore}{\kern0pt}ConIGA{\isacharunderscore}{\kern0pt}of{\isacharunderscore}{\kern0pt}fold%
\isanewline%
}%
\SNIP{SIGA-Paper-Statements:thm:c3-ConIGA-of-fold+1-1}{%
\isa{{\isasymlbrakk}\isaconst{c{\isadigit{3}}{\isacharunderscore}{\kern0pt}exG}\ \isavar{slt}\ \isavar{sR}\ \isavar{E}\ \isavar{ar}\ \isavar{lv}\ \isavar{ante}\ \isavar{X}\ \isavar{kU}\ \isavar{kH}{\isacharsemicolon}{\kern0pt}\ \isaconst{c{\isadigit{3}}{\isacharunderscore}{\kern0pt}exG{\isachardot}{\kern0pt}c{\isadigit{3}}Snd}\ \isavar{E}\ \isavar{ar}\ \isavar{ante}\ \isavar{X}\ \isavar{kH}\ {\isacharparenleft}{\kern0pt}\isaconst{drvChkIdxG}\ {\isacharparenleft}{\kern0pt}\isaconst{drvChkList}\ {\isacharat}{\kern0pt}\ {\isacharbrackleft}{\kern0pt}\isaconst{chkGfixIdx}{\isacharbrackright}{\kern0pt}{\isacharparenright}{\kern0pt}{\isacharparenright}{\kern0pt}\ {\isacharparenleft}{\kern0pt}\isaconst{drvChkIdxG}\ {\isacharparenleft}{\kern0pt}\isaconst{drvChkList}\ {\isacharat}{\kern0pt}\ {\isacharbrackleft}{\kern0pt}\isaconst{chkGfixIdx}{\isacharbrackright}{\kern0pt}{\isacharparenright}{\kern0pt}{\isacharparenright}{\kern0pt}{\isasymrbrakk}\ {\isasymLongrightarrow}\ \isaconst{prf{\isacharunderscore}{\kern0pt}derives{\isachardot}{\kern0pt}entails}\ {\isacharparenleft}{\kern0pt}\isaconst{sri{\isacharunderscore}{\kern0pt}host{\isachardot}{\kern0pt}sri{\isacharunderscore}{\kern0pt}derives}\ \isavar{E}\ \isavar{ar}\ \isavar{ante}\ \isavar{X}\ {\isacharparenleft}{\kern0pt}{\isasymlambda}{\isacharunderscore}{\kern0pt}\ {\isacharunderscore}{\kern0pt}{\isachardot}{\kern0pt}\ {\isacharbrackleft}{\kern0pt}{\isacharbrackright}{\kern0pt}{\isacharparenright}{\kern0pt}{\isacharparenright}{\kern0pt}\ {\isasymemptyset}\ \isaconst{ConIGA}}%
}%
\SNIP{SIGA-Paper-Statements:thm:c3-snd-table+1-0}{%
\isakeywordONE{thm}\isamarkupfalse%
\ c{\isadigit{3}}{\isacharunderscore}{\kern0pt}snd{\isacharunderscore}{\kern0pt}table%
\isanewline%
}%
\SNIP{SIGA-Paper-Statements:thm:c3-snd-table+1-1}{%
\isa{\isaconst{c{\isadigit{3}}{\isacharunderscore}{\kern0pt}exG}\ \isavar{slt}\ \isavar{sR}\ \isavar{E}\ \isavar{ar}\ \isavar{lv}\ \isavar{ante}\ \isavar{X}\ \isavar{kU}\ \isavar{kH}\ {\isasymLongrightarrow}\ \isaconst{c{\isadigit{3}}{\isacharunderscore}{\kern0pt}exG{\isachardot}{\kern0pt}c{\isadigit{3}}Snd}\ \isavar{E}\ \isavar{ar}\ \isavar{ante}\ \isavar{X}\ \isavar{kH}\ {\isacharparenleft}{\kern0pt}\isaconst{drvChkIdxG}\ {\isacharparenleft}{\kern0pt}\isaconst{drvChkList}\ {\isacharat}{\kern0pt}\ {\isacharbrackleft}{\kern0pt}\isaconst{chkGfixIdx}{\isacharbrackright}{\kern0pt}{\isacharparenright}{\kern0pt}{\isacharparenright}{\kern0pt}\ {\isacharparenleft}{\kern0pt}\isaconst{drvChkIdxG}\ {\isacharparenleft}{\kern0pt}\isaconst{drvChkList}\ {\isacharat}{\kern0pt}\ {\isacharbrackleft}{\kern0pt}\isaconst{chkGfixIdx}{\isacharbrackright}{\kern0pt}{\isacharparenright}{\kern0pt}{\isacharparenright}{\kern0pt}}%
}%
\SNIP{SIGA-Paper-Statements:thm:c3-nest+1-0}{%
\isakeywordONE{thm}\isamarkupfalse%
\ c{\isadigit{3}}{\isacharunderscore}{\kern0pt}nest%
\isanewline%
}%
\SNIP{SIGA-Paper-Statements:thm:c3-nest+1-1}{%
\isa{{\isasymlbrakk}\isaconst{c{\isadigit{3}}{\isacharunderscore}{\kern0pt}exG}\ \isavar{slt}\ \isavar{sR}\ \isavar{E}\ \isavar{ar}\ \isavar{lv}\ \isavar{ante}\ \isavar{X}\ \isavar{kU}\ \isavar{kH}{\isacharsemicolon}{\kern0pt}\ {\isasymAnd}\isabound{E}{\isachardot}{\kern0pt}\ \isabound{E}\ {\isasymin}\ \isaconst{set}\ \isavar{Es}\ {\isasymLongrightarrow}\ \isaconst{c{\isadigit{3}}{\isacharunderscore}{\kern0pt}exG{\isachardot}{\kern0pt}c{\isadigit{3}}Snd}\ \isavar{E}\ \isavar{ar}\ \isavar{ante}\ \isavar{X}\ \isavar{kH}\ \isavar{Dt}\ \isabound{E}{\isasymrbrakk}\ {\isasymLongrightarrow}\ \isaconst{c{\isadigit{3}}{\isacharunderscore}{\kern0pt}exG{\isachardot}{\kern0pt}c{\isadigit{3}}Snd}\ \isavar{E}\ \isavar{ar}\ \isavar{ante}\ \isavar{X}\ \isavar{kH}\ \isavar{Dt}\ {\isacharparenleft}{\kern0pt}\isaconst{orNestIdx}\ \isavar{Es}{\isacharparenright}{\kern0pt}}%
}%
\SNIP{SIGA-Paper-Statements:thm:c3-nd-root+1-0}{%
\isakeywordONE{thm}\isamarkupfalse%
\ c{\isadigit{3}}{\isacharunderscore}{\kern0pt}nd{\isacharunderscore}{\kern0pt}root%
\isanewline%
}%
\SNIP{SIGA-Paper-Statements:thm:c3-nd-root+1-1}{%
\isa{{\isasymlbrakk}\isaconst{c{\isadigit{3}}{\isacharunderscore}{\kern0pt}exG}\ \isavar{slt}\ \isavar{sR}\ \isavar{E}\ \isavar{ar}\ \isavar{lv}\ \isavar{ante}\ \isavar{X}\ \isavar{kU}\ \isavar{kH}{\isacharsemicolon}{\kern0pt}\ \isaconst{wfcW}\ {\isacharparenleft}{\kern0pt}\isaconst{wftx}\ \isavar{E}{\isacharparenright}{\kern0pt}\ \isavar{{\isasymGamma}}{\isacharsemicolon}{\kern0pt}\ \isaconst{prf{\isacharunderscore}{\kern0pt}derives{\isachardot}{\kern0pt}entails}\ {\isacharparenleft}{\kern0pt}\isaconst{sri{\isacharunderscore}{\kern0pt}host{\isachardot}{\kern0pt}sri{\isacharunderscore}{\kern0pt}derives}\ \isavar{E}\ \isavar{ar}\ \isavar{ante}\ \isavar{X}\ {\isacharparenleft}{\kern0pt}{\isasymlambda}{\isacharunderscore}{\kern0pt}\ {\isacharunderscore}{\kern0pt}{\isachardot}{\kern0pt}\ {\isacharbrackleft}{\kern0pt}{\isacharbrackright}{\kern0pt}{\isacharparenright}{\kern0pt}{\isacharparenright}{\kern0pt}\ \isavar{{\isasymGamma}}\ {\isacharparenleft}{\kern0pt}\isavar{j}\ \isactrlbold N{\isacharparenright}{\kern0pt}{\isacharsemicolon}{\kern0pt}\ \isaconst{wft}\ \isavar{j}{\isacharsemicolon}{\kern0pt}\ \isaconst{prf{\isacharunderscore}{\kern0pt}derives{\isachardot}{\kern0pt}entails}\ {\isacharparenleft}{\kern0pt}\isaconst{sri{\isacharunderscore}{\kern0pt}host{\isachardot}{\kern0pt}sri{\isacharunderscore}{\kern0pt}derives}\ \isavar{E}\ \isavar{ar}\ \isavar{ante}\ \isavar{X}\ {\isacharparenleft}{\kern0pt}{\isasymlambda}{\isacharunderscore}{\kern0pt}\ {\isacharunderscore}{\kern0pt}{\isachardot}{\kern0pt}\ {\isacharbrackleft}{\kern0pt}{\isacharbrackright}{\kern0pt}{\isacharparenright}{\kern0pt}{\isacharparenright}{\kern0pt}\ \isavar{{\isasymGamma}}\ {\isacharparenleft}{\kern0pt}\isaconst{cmp}\ \isaconst{length{\isacharunderscore}{\kern0pt}encIdx}\ \isactrlbold {\isasymcdot}\ \isaconst{cpFst}\ \isavar{j}\ \isactrlbold {\isasymcdot}\ \isaconst{cpFst}\ \isavar{j}\ \isactrlbold {\isacharequal}{\kern0pt}\ \isactrlbold {\isadigit{0}}{\isacharparenright}{\kern0pt}{\isacharsemicolon}{\kern0pt}\ \isaconst{prf{\isacharunderscore}{\kern0pt}derives{\isachardot}{\kern0pt}entails}\ {\isacharparenleft}{\kern0pt}\isaconst{sri{\isacharunderscore}{\kern0pt}host{\isachardot}{\kern0pt}sri{\isacharunderscore}{\kern0pt}derives}\ \isavar{E}\ \isavar{ar}\ \isavar{ante}\ \isavar{X}\ {\isacharparenleft}{\kern0pt}{\isasymlambda}{\isacharunderscore}{\kern0pt}\ {\isacharunderscore}{\kern0pt}{\isachardot}{\kern0pt}\ {\isacharbrackleft}{\kern0pt}{\isacharbrackright}{\kern0pt}{\isacharparenright}{\kern0pt}{\isacharparenright}{\kern0pt}\ \isavar{{\isasymGamma}}\ {\isacharparenleft}{\kern0pt}\isaconst{cmp}\ \isaconst{clScIdx}\ \isactrlbold {\isasymcdot}\ \isactrlbold {\isadigit{0}}\ \isactrlbold {\isasymcdot}\ \isaconst{cpSnd}\ \isavar{j}\ \isactrlbold {\isasymnoteq}\ \isactrlbold {\isadigit{0}}{\isacharparenright}{\kern0pt}{\isacharsemicolon}{\kern0pt}\ \isaconst{prf{\isacharunderscore}{\kern0pt}derives{\isachardot}{\kern0pt}entails}\ {\isacharparenleft}{\kern0pt}\isaconst{sri{\isacharunderscore}{\kern0pt}host{\isachardot}{\kern0pt}sri{\isacharunderscore}{\kern0pt}derives}\ \isavar{E}\ \isavar{ar}\ \isavar{ante}\ \isavar{X}\ {\isacharparenleft}{\kern0pt}{\isasymlambda}{\isacharunderscore}{\kern0pt}\ {\isacharunderscore}{\kern0pt}{\isachardot}{\kern0pt}\ {\isacharbrackleft}{\kern0pt}{\isacharbrackright}{\kern0pt}{\isacharparenright}{\kern0pt}{\isacharparenright}{\kern0pt}\ \isavar{{\isasymGamma}}\ {\isacharparenleft}{\kern0pt}\isaconst{c{\isadigit{3}}{\isacharunderscore}{\kern0pt}exG{\isachardot}{\kern0pt}c{\isadigit{3}}NdG}\ \isavar{kH}\ \isavar{j}\ {\isacharparenleft}{\kern0pt}\isactrlbold S\ \isavar{j}{\isacharparenright}{\kern0pt}{\isacharparenright}{\kern0pt}{\isasymrbrakk}\ {\isasymLongrightarrow}\ \isaconst{prf{\isacharunderscore}{\kern0pt}derives{\isachardot}{\kern0pt}entails}\ {\isacharparenleft}{\kern0pt}\isaconst{sri{\isacharunderscore}{\kern0pt}host{\isachardot}{\kern0pt}sri{\isacharunderscore}{\kern0pt}derives}\ \isavar{E}\ \isavar{ar}\ \isavar{ante}\ \isavar{X}\ {\isacharparenleft}{\kern0pt}{\isasymlambda}{\isacharunderscore}{\kern0pt}\ {\isacharunderscore}{\kern0pt}{\isachardot}{\kern0pt}\ {\isacharbrackleft}{\kern0pt}{\isacharbrackright}{\kern0pt}{\isacharparenright}{\kern0pt}{\isacharparenright}{\kern0pt}\ \isavar{{\isasymGamma}}\ {\isacharparenleft}{\kern0pt}\isaconst{tV}\ \isaconst{trmTr}\ {\isacharparenleft}{\kern0pt}\isaconst{iSubM}\ \isactrlbold {\isadigit{0}}\ {\isacharparenleft}{\kern0pt}\isaconst{cpSnd}\ \isavar{j}{\isacharparenright}{\kern0pt}{\isacharparenright}{\kern0pt}\ {\isacharparenleft}{\kern0pt}\isactrlbold n\isaconst{Suc}\ {\isadigit{0}}{\isacharparenright}{\kern0pt}{\isacharparenright}{\kern0pt}}%
}%
\SNIP{SIGA-Paper-Statements:thm:c3-root-step+1-0}{%
\isakeywordONE{thm}\isamarkupfalse%
\ c{\isadigit{3}}{\isacharunderscore}{\kern0pt}root{\isacharunderscore}{\kern0pt}step%
\isanewline%
}%
\SNIP{SIGA-Paper-Statements:thm:c3-root-step+1-1}{%
\isa{{\isasymlbrakk}\isaconst{c{\isadigit{3}}{\isacharunderscore}{\kern0pt}exG}\ \isavar{slt}\ \isavar{sR}\ \isavar{E}\ \isavar{ar}\ \isavar{lv}\ \isavar{ante}\ \isavar{X}\ \isavar{kU}\ \isavar{kH}{\isacharsemicolon}{\kern0pt}\ \isaconst{wfcW}\ {\isacharparenleft}{\kern0pt}\isaconst{wftx}\ \isavar{E}{\isacharparenright}{\kern0pt}\ \isavar{{\isasymTheta}}{\isacharsemicolon}{\kern0pt}\ \isaconst{prf{\isacharunderscore}{\kern0pt}derives{\isachardot}{\kern0pt}entails}\ {\isacharparenleft}{\kern0pt}\isaconst{sri{\isacharunderscore}{\kern0pt}host{\isachardot}{\kern0pt}sri{\isacharunderscore}{\kern0pt}derives}\ \isavar{E}\ \isavar{ar}\ \isavar{ante}\ \isavar{X}\ {\isacharparenleft}{\kern0pt}{\isasymlambda}{\isacharunderscore}{\kern0pt}\ {\isacharunderscore}{\kern0pt}{\isachardot}{\kern0pt}\ {\isacharbrackleft}{\kern0pt}{\isacharbrackright}{\kern0pt}{\isacharparenright}{\kern0pt}{\isacharparenright}{\kern0pt}\ \isavar{{\isasymTheta}}\ {\isacharparenleft}{\kern0pt}\isavar{j}\ \isactrlbold N{\isacharparenright}{\kern0pt}{\isacharsemicolon}{\kern0pt}\ \isaconst{prf{\isacharunderscore}{\kern0pt}derives{\isachardot}{\kern0pt}entails}\ {\isacharparenleft}{\kern0pt}\isaconst{sri{\isacharunderscore}{\kern0pt}host{\isachardot}{\kern0pt}sri{\isacharunderscore}{\kern0pt}derives}\ \isavar{E}\ \isavar{ar}\ \isavar{ante}\ \isavar{X}\ {\isacharparenleft}{\kern0pt}{\isasymlambda}{\isacharunderscore}{\kern0pt}\ {\isacharunderscore}{\kern0pt}{\isachardot}{\kern0pt}\ {\isacharbrackleft}{\kern0pt}{\isacharbrackright}{\kern0pt}{\isacharparenright}{\kern0pt}{\isacharparenright}{\kern0pt}\ \isavar{{\isasymTheta}}\ {\isacharparenleft}{\kern0pt}\isavar{m}\ \isactrlbold N{\isacharparenright}{\kern0pt}{\isacharsemicolon}{\kern0pt}\ \isaconst{prf{\isacharunderscore}{\kern0pt}derives{\isachardot}{\kern0pt}entails}\ {\isacharparenleft}{\kern0pt}\isaconst{sri{\isacharunderscore}{\kern0pt}host{\isachardot}{\kern0pt}sri{\isacharunderscore}{\kern0pt}derives}\ \isavar{E}\ \isavar{ar}\ \isavar{ante}\ \isavar{X}\ {\isacharparenleft}{\kern0pt}{\isasymlambda}{\isacharunderscore}{\kern0pt}\ {\isacharunderscore}{\kern0pt}{\isachardot}{\kern0pt}\ {\isacharbrackleft}{\kern0pt}{\isacharbrackright}{\kern0pt}{\isacharparenright}{\kern0pt}{\isacharparenright}{\kern0pt}\ \isavar{{\isasymTheta}}\ {\isacharparenleft}{\kern0pt}\isaconst{cmp}\ \isaconst{length{\isacharunderscore}{\kern0pt}encIdx}\ \isactrlbold {\isasymcdot}\ \isaconst{cpFst}\ \isavar{j}\ \isactrlbold {\isasymcdot}\ \isaconst{cpFst}\ \isavar{j}\ \isactrlbold {\isacharequal}{\kern0pt}\ \isactrlbold {\isadigit{0}}{\isacharparenright}{\kern0pt}{\isacharsemicolon}{\kern0pt}\ \isaconst{prf{\isacharunderscore}{\kern0pt}derives{\isachardot}{\kern0pt}entails}\ {\isacharparenleft}{\kern0pt}\isaconst{sri{\isacharunderscore}{\kern0pt}host{\isachardot}{\kern0pt}sri{\isacharunderscore}{\kern0pt}derives}\ \isavar{E}\ \isavar{ar}\ \isavar{ante}\ \isavar{X}\ {\isacharparenleft}{\kern0pt}{\isasymlambda}{\isacharunderscore}{\kern0pt}\ {\isacharunderscore}{\kern0pt}{\isachardot}{\kern0pt}\ {\isacharbrackleft}{\kern0pt}{\isacharbrackright}{\kern0pt}{\isacharparenright}{\kern0pt}{\isacharparenright}{\kern0pt}\ \isavar{{\isasymTheta}}\ {\isacharparenleft}{\kern0pt}\isaconst{cmp}\ \isaconst{clScIdx}\ \isactrlbold {\isasymcdot}\ \isactrlbold {\isadigit{0}}\ \isactrlbold {\isasymcdot}\ \isaconst{cpSnd}\ \isavar{j}\ \isactrlbold {\isasymnoteq}\ \isactrlbold {\isadigit{0}}{\isacharparenright}{\kern0pt}{\isacharsemicolon}{\kern0pt}\ \isaconst{prf{\isacharunderscore}{\kern0pt}derives{\isachardot}{\kern0pt}entails}\ {\isacharparenleft}{\kern0pt}\isaconst{sri{\isacharunderscore}{\kern0pt}host{\isachardot}{\kern0pt}sri{\isacharunderscore}{\kern0pt}derives}\ \isavar{E}\ \isavar{ar}\ \isavar{ante}\ \isavar{X}\ {\isacharparenleft}{\kern0pt}{\isasymlambda}{\isacharunderscore}{\kern0pt}\ {\isacharunderscore}{\kern0pt}{\isachardot}{\kern0pt}\ {\isacharbrackleft}{\kern0pt}{\isacharbrackright}{\kern0pt}{\isacharparenright}{\kern0pt}{\isacharparenright}{\kern0pt}\ \isavar{{\isasymTheta}}\ {\isacharparenleft}{\kern0pt}\isaconst{c{\isadigit{3}}{\isacharunderscore}{\kern0pt}exG{\isachardot}{\kern0pt}c{\isadigit{3}}NdG}\ \isavar{kH}\ \isavar{j}\ {\isacharparenleft}{\kern0pt}\isactrlbold S\ \isavar{m}{\isacharparenright}{\kern0pt}{\isacharparenright}{\kern0pt}{\isacharsemicolon}{\kern0pt}\ \isaconst{wft}\ \isavar{j}{\isacharsemicolon}{\kern0pt}\ \isaconst{wft}\ \isavar{m}{\isasymrbrakk}\ {\isasymLongrightarrow}\ \isaconst{prf{\isacharunderscore}{\kern0pt}derives{\isachardot}{\kern0pt}entails}\ {\isacharparenleft}{\kern0pt}\isaconst{sri{\isacharunderscore}{\kern0pt}host{\isachardot}{\kern0pt}sri{\isacharunderscore}{\kern0pt}derives}\ \isavar{E}\ \isavar{ar}\ \isavar{ante}\ \isavar{X}\ {\isacharparenleft}{\kern0pt}{\isasymlambda}{\isacharunderscore}{\kern0pt}\ {\isacharunderscore}{\kern0pt}{\isachardot}{\kern0pt}\ {\isacharbrackleft}{\kern0pt}{\isacharbrackright}{\kern0pt}{\isacharparenright}{\kern0pt}{\isacharparenright}{\kern0pt}\ \isavar{{\isasymTheta}}\ {\isacharparenleft}{\kern0pt}\isaconst{c{\isadigit{3}}{\isacharunderscore}{\kern0pt}exG{\isachardot}{\kern0pt}c{\isadigit{3}}NdG}\ \isavar{kH}\ \isavar{j}\ \isavar{m}{\isacharparenright}{\kern0pt}}%
}%
\SNIP{SIGA-Paper-Statements:thm:c3-nd-intro+1-0}{%
\isakeywordONE{thm}\isamarkupfalse%
\ c{\isadigit{3}}{\isacharunderscore}{\kern0pt}nd{\isacharunderscore}{\kern0pt}intro%
\isanewline%
}%
\SNIP{SIGA-Paper-Statements:thm:c3-nd-intro+1-1}{%
\isa{{\isasymlbrakk}\isaconst{c{\isadigit{3}}{\isacharunderscore}{\kern0pt}exG}\ \isavar{slt}\ \isavar{sR}\ \isavar{E}\ \isavar{ar}\ \isavar{lv}\ \isavar{ante}\ \isavar{X}\ \isavar{kU}\ \isavar{kH}{\isacharsemicolon}{\kern0pt}\ \isaconst{wfcW}\ {\isacharparenleft}{\kern0pt}\isaconst{wftx}\ \isavar{E}{\isacharparenright}{\kern0pt}\ \isavar{{\isasymGamma}}{\isacharsemicolon}{\kern0pt}\ \isaconst{prf{\isacharunderscore}{\kern0pt}derives{\isachardot}{\kern0pt}entails}\ {\isacharparenleft}{\kern0pt}\isaconst{sri{\isacharunderscore}{\kern0pt}host{\isachardot}{\kern0pt}sri{\isacharunderscore}{\kern0pt}derives}\ \isavar{E}\ \isavar{ar}\ \isavar{ante}\ \isavar{X}\ {\isacharparenleft}{\kern0pt}{\isasymlambda}{\isacharunderscore}{\kern0pt}\ {\isacharunderscore}{\kern0pt}{\isachardot}{\kern0pt}\ {\isacharbrackleft}{\kern0pt}{\isacharbrackright}{\kern0pt}{\isacharparenright}{\kern0pt}{\isacharparenright}{\kern0pt}\ \isavar{{\isasymGamma}}\ {\isacharparenleft}{\kern0pt}\isavar{j}\ \isactrlbold N{\isacharparenright}{\kern0pt}{\isacharsemicolon}{\kern0pt}\ \isaconst{prf{\isacharunderscore}{\kern0pt}derives{\isachardot}{\kern0pt}entails}\ {\isacharparenleft}{\kern0pt}\isaconst{sri{\isacharunderscore}{\kern0pt}host{\isachardot}{\kern0pt}sri{\isacharunderscore}{\kern0pt}derives}\ \isavar{E}\ \isavar{ar}\ \isavar{ante}\ \isavar{X}\ {\isacharparenleft}{\kern0pt}{\isasymlambda}{\isacharunderscore}{\kern0pt}\ {\isacharunderscore}{\kern0pt}{\isachardot}{\kern0pt}\ {\isacharbrackleft}{\kern0pt}{\isacharbrackright}{\kern0pt}{\isacharparenright}{\kern0pt}{\isacharparenright}{\kern0pt}\ \isavar{{\isasymGamma}}\ {\isacharparenleft}{\kern0pt}\isavar{B}\ \isactrlbold N{\isacharparenright}{\kern0pt}{\isacharsemicolon}{\kern0pt}\ \isaconst{wft}\ \isavar{j}{\isacharsemicolon}{\kern0pt}\ \isaconst{wft}\ \isavar{B}{\isacharsemicolon}{\kern0pt}\ {\isasymAnd}\isabound{{\isasymTheta}}\ \isabound{z}{\isachardot}{\kern0pt}\ {\isasymlbrakk}\isaconst{wfcW}\ {\isacharparenleft}{\kern0pt}\isaconst{wftx}\ \isavar{E}{\isacharparenright}{\kern0pt}\ \isabound{{\isasymTheta}}{\isacharsemicolon}{\kern0pt}\ {\isasymAnd}\isabound{{\isasymphi}}{\isachardot}{\kern0pt}\ \isaconst{prf{\isacharunderscore}{\kern0pt}derives{\isachardot}{\kern0pt}entails}\ {\isacharparenleft}{\kern0pt}\isaconst{sri{\isacharunderscore}{\kern0pt}host{\isachardot}{\kern0pt}sri{\isacharunderscore}{\kern0pt}derives}\ \isavar{E}\ \isavar{ar}\ \isavar{ante}\ \isavar{X}\ {\isacharparenleft}{\kern0pt}{\isasymlambda}{\isacharunderscore}{\kern0pt}\ {\isacharunderscore}{\kern0pt}{\isachardot}{\kern0pt}\ {\isacharbrackleft}{\kern0pt}{\isacharbrackright}{\kern0pt}{\isacharparenright}{\kern0pt}{\isacharparenright}{\kern0pt}\ \isavar{{\isasymGamma}}\ \isabound{{\isasymphi}}\ {\isasymLongrightarrow}\ \isaconst{prf{\isacharunderscore}{\kern0pt}derives{\isachardot}{\kern0pt}entails}\ {\isacharparenleft}{\kern0pt}\isaconst{sri{\isacharunderscore}{\kern0pt}host{\isachardot}{\kern0pt}sri{\isacharunderscore}{\kern0pt}derives}\ \isavar{E}\ \isavar{ar}\ \isavar{ante}\ \isavar{X}\ {\isacharparenleft}{\kern0pt}{\isasymlambda}{\isacharunderscore}{\kern0pt}\ {\isacharunderscore}{\kern0pt}{\isachardot}{\kern0pt}\ {\isacharbrackleft}{\kern0pt}{\isacharbrackright}{\kern0pt}{\isacharparenright}{\kern0pt}{\isacharparenright}{\kern0pt}\ \isabound{{\isasymTheta}}\ \isabound{{\isasymphi}}{\isacharsemicolon}{\kern0pt}\ \isaconst{wft}\ \isabound{z}{\isacharsemicolon}{\kern0pt}\ \isaconst{prf{\isacharunderscore}{\kern0pt}derives{\isachardot}{\kern0pt}entails}\ {\isacharparenleft}{\kern0pt}\isaconst{sri{\isacharunderscore}{\kern0pt}host{\isachardot}{\kern0pt}sri{\isacharunderscore}{\kern0pt}derives}\ \isavar{E}\ \isavar{ar}\ \isavar{ante}\ \isavar{X}\ {\isacharparenleft}{\kern0pt}{\isasymlambda}{\isacharunderscore}{\kern0pt}\ {\isacharunderscore}{\kern0pt}{\isachardot}{\kern0pt}\ {\isacharbrackleft}{\kern0pt}{\isacharbrackright}{\kern0pt}{\isacharparenright}{\kern0pt}{\isacharparenright}{\kern0pt}\ \isabound{{\isasymTheta}}\ {\isacharparenleft}{\kern0pt}\isabound{z}\ \isactrlbold N{\isacharparenright}{\kern0pt}{\isacharsemicolon}{\kern0pt}\ \isaconst{prf{\isacharunderscore}{\kern0pt}derives{\isachardot}{\kern0pt}entails}\ {\isacharparenleft}{\kern0pt}\isaconst{sri{\isacharunderscore}{\kern0pt}host{\isachardot}{\kern0pt}sri{\isacharunderscore}{\kern0pt}derives}\ \isavar{E}\ \isavar{ar}\ \isavar{ante}\ \isavar{X}\ {\isacharparenleft}{\kern0pt}{\isasymlambda}{\isacharunderscore}{\kern0pt}\ {\isacharunderscore}{\kern0pt}{\isachardot}{\kern0pt}\ {\isacharbrackleft}{\kern0pt}{\isacharbrackright}{\kern0pt}{\isacharparenright}{\kern0pt}{\isacharparenright}{\kern0pt}\ \isabound{{\isasymTheta}}\ {\isacharparenleft}{\kern0pt}\isaconst{fkiGz}\ \isactrlbold {\isasymcdot}\ \isabound{z}{\isacharparenright}{\kern0pt}{\isacharsemicolon}{\kern0pt}\ \isaconst{prf{\isacharunderscore}{\kern0pt}derives{\isachardot}{\kern0pt}entails}\ {\isacharparenleft}{\kern0pt}\isaconst{sri{\isacharunderscore}{\kern0pt}host{\isachardot}{\kern0pt}sri{\isacharunderscore}{\kern0pt}derives}\ \isavar{E}\ \isavar{ar}\ \isavar{ante}\ \isavar{X}\ {\isacharparenleft}{\kern0pt}{\isasymlambda}{\isacharunderscore}{\kern0pt}\ {\isacharunderscore}{\kern0pt}{\isachardot}{\kern0pt}\ {\isacharbrackleft}{\kern0pt}{\isacharbrackright}{\kern0pt}{\isacharparenright}{\kern0pt}{\isacharparenright}{\kern0pt}\ \isabound{{\isasymTheta}}\ {\isacharparenleft}{\kern0pt}\isaconst{cmp}\ \isaconst{allClIdx}\ \isactrlbold {\isasymcdot}\ \isabound{z}\ \isactrlbold {\isasymcdot}\ \isavar{B}\ \isactrlbold {\isasymnoteq}\ \isactrlbold {\isadigit{0}}{\isacharparenright}{\kern0pt}{\isacharsemicolon}{\kern0pt}\ \isaconst{prf{\isacharunderscore}{\kern0pt}derives{\isachardot}{\kern0pt}entails}\ {\isacharparenleft}{\kern0pt}\isaconst{sri{\isacharunderscore}{\kern0pt}host{\isachardot}{\kern0pt}sri{\isacharunderscore}{\kern0pt}derives}\ \isavar{E}\ \isavar{ar}\ \isavar{ante}\ \isavar{X}\ {\isacharparenleft}{\kern0pt}{\isasymlambda}{\isacharunderscore}{\kern0pt}\ {\isacharunderscore}{\kern0pt}{\isachardot}{\kern0pt}\ {\isacharbrackleft}{\kern0pt}{\isacharbrackright}{\kern0pt}{\isacharparenright}{\kern0pt}{\isacharparenright}{\kern0pt}\ \isabound{{\isasymTheta}}\ {\isacharparenleft}{\kern0pt}\isaconst{HypT}\ \isaconst{trmTr}\ \isabound{z}\ {\isacharparenleft}{\kern0pt}\isaconst{cpFst}\ \isavar{j}{\isacharparenright}{\kern0pt}{\isacharparenright}{\kern0pt}{\isasymrbrakk}\ {\isasymLongrightarrow}\ \isaconst{prf{\isacharunderscore}{\kern0pt}derives{\isachardot}{\kern0pt}entails}\ {\isacharparenleft}{\kern0pt}\isaconst{sri{\isacharunderscore}{\kern0pt}host{\isachardot}{\kern0pt}sri{\isacharunderscore}{\kern0pt}derives}\ \isavar{E}\ \isavar{ar}\ \isavar{ante}\ \isavar{X}\ {\isacharparenleft}{\kern0pt}{\isasymlambda}{\isacharunderscore}{\kern0pt}\ {\isacharunderscore}{\kern0pt}{\isachardot}{\kern0pt}\ {\isacharbrackleft}{\kern0pt}{\isacharbrackright}{\kern0pt}{\isacharparenright}{\kern0pt}{\isacharparenright}{\kern0pt}\ \isabound{{\isasymTheta}}\ {\isacharparenleft}{\kern0pt}\isaconst{tV}\ \isaconst{trmTr}\ {\isacharparenleft}{\kern0pt}\isaconst{iSubM}\ \isabound{z}\ {\isacharparenleft}{\kern0pt}\isaconst{cpSnd}\ \isavar{j}{\isacharparenright}{\kern0pt}{\isacharparenright}{\kern0pt}\ {\isacharparenleft}{\kern0pt}\isactrlbold n\isaconst{Suc}\ {\isadigit{0}}{\isacharparenright}{\kern0pt}{\isacharparenright}{\kern0pt}{\isasymrbrakk}\ {\isasymLongrightarrow}\ \isaconst{prf{\isacharunderscore}{\kern0pt}derives{\isachardot}{\kern0pt}entails}\ {\isacharparenleft}{\kern0pt}\isaconst{sri{\isacharunderscore}{\kern0pt}host{\isachardot}{\kern0pt}sri{\isacharunderscore}{\kern0pt}derives}\ \isavar{E}\ \isavar{ar}\ \isavar{ante}\ \isavar{X}\ {\isacharparenleft}{\kern0pt}{\isasymlambda}{\isacharunderscore}{\kern0pt}\ {\isacharunderscore}{\kern0pt}{\isachardot}{\kern0pt}\ {\isacharbrackleft}{\kern0pt}{\isacharbrackright}{\kern0pt}{\isacharparenright}{\kern0pt}{\isacharparenright}{\kern0pt}\ \isavar{{\isasymGamma}}\ {\isacharparenleft}{\kern0pt}\isaconst{c{\isadigit{3}}{\isacharunderscore}{\kern0pt}exG{\isachardot}{\kern0pt}c{\isadigit{3}}NdG}\ \isavar{kH}\ \isavar{j}\ \isavar{B}{\isacharparenright}{\kern0pt}}%
}%
\SNIP{SIGA-Paper-Statements:thm:c3-nd-use+1-0}{%
\isakeywordONE{thm}\isamarkupfalse%
\ c{\isadigit{3}}{\isacharunderscore}{\kern0pt}nd{\isacharunderscore}{\kern0pt}use%
\isanewline%
}%
\SNIP{SIGA-Paper-Statements:thm:c3-nd-use+1-1}{%
\isa{{\isasymlbrakk}\isaconst{c{\isadigit{3}}{\isacharunderscore}{\kern0pt}exG}\ \isavar{slt}\ \isavar{sR}\ \isavar{E}\ \isavar{ar}\ \isavar{lv}\ \isavar{ante}\ \isavar{X}\ \isavar{kU}\ \isavar{kH}{\isacharsemicolon}{\kern0pt}\ \isaconst{prf{\isacharunderscore}{\kern0pt}derives{\isachardot}{\kern0pt}entails}\ {\isacharparenleft}{\kern0pt}\isaconst{sri{\isacharunderscore}{\kern0pt}host{\isachardot}{\kern0pt}sri{\isacharunderscore}{\kern0pt}derives}\ \isavar{E}\ \isavar{ar}\ \isavar{ante}\ \isavar{X}\ {\isacharparenleft}{\kern0pt}{\isasymlambda}{\isacharunderscore}{\kern0pt}\ {\isacharunderscore}{\kern0pt}{\isachardot}{\kern0pt}\ {\isacharbrackleft}{\kern0pt}{\isacharbrackright}{\kern0pt}{\isacharparenright}{\kern0pt}{\isacharparenright}{\kern0pt}\ \isavar{{\isasymGamma}}\ {\isacharparenleft}{\kern0pt}\isaconst{c{\isadigit{3}}{\isacharunderscore}{\kern0pt}exG{\isachardot}{\kern0pt}c{\isadigit{3}}NdG}\ \isavar{kH}\ \isavar{j}\ \isavar{B}{\isacharparenright}{\kern0pt}{\isacharsemicolon}{\kern0pt}\ \isaconst{prf{\isacharunderscore}{\kern0pt}derives{\isachardot}{\kern0pt}entails}\ {\isacharparenleft}{\kern0pt}\isaconst{sri{\isacharunderscore}{\kern0pt}host{\isachardot}{\kern0pt}sri{\isacharunderscore}{\kern0pt}derives}\ \isavar{E}\ \isavar{ar}\ \isavar{ante}\ \isavar{X}\ {\isacharparenleft}{\kern0pt}{\isasymlambda}{\isacharunderscore}{\kern0pt}\ {\isacharunderscore}{\kern0pt}{\isachardot}{\kern0pt}\ {\isacharbrackleft}{\kern0pt}{\isacharbrackright}{\kern0pt}{\isacharparenright}{\kern0pt}{\isacharparenright}{\kern0pt}\ \isavar{{\isasymGamma}}\ {\isacharparenleft}{\kern0pt}\isavar{z}\ \isactrlbold N{\isacharparenright}{\kern0pt}{\isacharsemicolon}{\kern0pt}\ \isaconst{prf{\isacharunderscore}{\kern0pt}derives{\isachardot}{\kern0pt}entails}\ {\isacharparenleft}{\kern0pt}\isaconst{sri{\isacharunderscore}{\kern0pt}host{\isachardot}{\kern0pt}sri{\isacharunderscore}{\kern0pt}derives}\ \isavar{E}\ \isavar{ar}\ \isavar{ante}\ \isavar{X}\ {\isacharparenleft}{\kern0pt}{\isasymlambda}{\isacharunderscore}{\kern0pt}\ {\isacharunderscore}{\kern0pt}{\isachardot}{\kern0pt}\ {\isacharbrackleft}{\kern0pt}{\isacharbrackright}{\kern0pt}{\isacharparenright}{\kern0pt}{\isacharparenright}{\kern0pt}\ \isavar{{\isasymGamma}}\ {\isacharparenleft}{\kern0pt}\isavar{j}\ \isactrlbold N{\isacharparenright}{\kern0pt}{\isacharsemicolon}{\kern0pt}\ \isaconst{wft}\ \isavar{z}{\isacharsemicolon}{\kern0pt}\ \isaconst{wft}\ \isavar{j}{\isacharsemicolon}{\kern0pt}\ \isaconst{wft}\ \isavar{B}{\isacharsemicolon}{\kern0pt}\ \isaconst{prf{\isacharunderscore}{\kern0pt}derives{\isachardot}{\kern0pt}entails}\ {\isacharparenleft}{\kern0pt}\isaconst{sri{\isacharunderscore}{\kern0pt}host{\isachardot}{\kern0pt}sri{\isacharunderscore}{\kern0pt}derives}\ \isavar{E}\ \isavar{ar}\ \isavar{ante}\ \isavar{X}\ {\isacharparenleft}{\kern0pt}{\isasymlambda}{\isacharunderscore}{\kern0pt}\ {\isacharunderscore}{\kern0pt}{\isachardot}{\kern0pt}\ {\isacharbrackleft}{\kern0pt}{\isacharbrackright}{\kern0pt}{\isacharparenright}{\kern0pt}{\isacharparenright}{\kern0pt}\ \isavar{{\isasymGamma}}\ {\isacharparenleft}{\kern0pt}\isaconst{fkiGz}\ \isactrlbold {\isasymcdot}\ \isavar{z}{\isacharparenright}{\kern0pt}{\isacharsemicolon}{\kern0pt}\ \isaconst{prf{\isacharunderscore}{\kern0pt}derives{\isachardot}{\kern0pt}entails}\ {\isacharparenleft}{\kern0pt}\isaconst{sri{\isacharunderscore}{\kern0pt}host{\isachardot}{\kern0pt}sri{\isacharunderscore}{\kern0pt}derives}\ \isavar{E}\ \isavar{ar}\ \isavar{ante}\ \isavar{X}\ {\isacharparenleft}{\kern0pt}{\isasymlambda}{\isacharunderscore}{\kern0pt}\ {\isacharunderscore}{\kern0pt}{\isachardot}{\kern0pt}\ {\isacharbrackleft}{\kern0pt}{\isacharbrackright}{\kern0pt}{\isacharparenright}{\kern0pt}{\isacharparenright}{\kern0pt}\ \isavar{{\isasymGamma}}\ {\isacharparenleft}{\kern0pt}\isaconst{cmp}\ \isaconst{allClIdx}\ \isactrlbold {\isasymcdot}\ \isavar{z}\ \isactrlbold {\isasymcdot}\ \isavar{B}\ \isactrlbold {\isasymnoteq}\ \isactrlbold {\isadigit{0}}{\isacharparenright}{\kern0pt}{\isacharsemicolon}{\kern0pt}\ \isaconst{prf{\isacharunderscore}{\kern0pt}derives{\isachardot}{\kern0pt}entails}\ {\isacharparenleft}{\kern0pt}\isaconst{sri{\isacharunderscore}{\kern0pt}host{\isachardot}{\kern0pt}sri{\isacharunderscore}{\kern0pt}derives}\ \isavar{E}\ \isavar{ar}\ \isavar{ante}\ \isavar{X}\ {\isacharparenleft}{\kern0pt}{\isasymlambda}{\isacharunderscore}{\kern0pt}\ {\isacharunderscore}{\kern0pt}{\isachardot}{\kern0pt}\ {\isacharbrackleft}{\kern0pt}{\isacharbrackright}{\kern0pt}{\isacharparenright}{\kern0pt}{\isacharparenright}{\kern0pt}\ \isavar{{\isasymGamma}}\ {\isacharparenleft}{\kern0pt}\isaconst{HypT}\ \isaconst{trmTr}\ \isavar{z}\ {\isacharparenleft}{\kern0pt}\isaconst{cpFst}\ \isavar{j}{\isacharparenright}{\kern0pt}{\isacharparenright}{\kern0pt}{\isasymrbrakk}\ {\isasymLongrightarrow}\ \isaconst{prf{\isacharunderscore}{\kern0pt}derives{\isachardot}{\kern0pt}entails}\ {\isacharparenleft}{\kern0pt}\isaconst{sri{\isacharunderscore}{\kern0pt}host{\isachardot}{\kern0pt}sri{\isacharunderscore}{\kern0pt}derives}\ \isavar{E}\ \isavar{ar}\ \isavar{ante}\ \isavar{X}\ {\isacharparenleft}{\kern0pt}{\isasymlambda}{\isacharunderscore}{\kern0pt}\ {\isacharunderscore}{\kern0pt}{\isachardot}{\kern0pt}\ {\isacharbrackleft}{\kern0pt}{\isacharbrackright}{\kern0pt}{\isacharparenright}{\kern0pt}{\isacharparenright}{\kern0pt}\ \isavar{{\isasymGamma}}\ {\isacharparenleft}{\kern0pt}\isaconst{tV}\ \isaconst{trmTr}\ {\isacharparenleft}{\kern0pt}\isaconst{iSubM}\ \isavar{z}\ {\isacharparenleft}{\kern0pt}\isaconst{cpSnd}\ \isavar{j}{\isacharparenright}{\kern0pt}{\isacharparenright}{\kern0pt}\ {\isacharparenleft}{\kern0pt}\isactrlbold n\isaconst{Suc}\ {\isadigit{0}}{\isacharparenright}{\kern0pt}{\isacharparenright}{\kern0pt}}%
}%
\SNIP{SIGA-Paper-Statements:thm:c3-nd-cite+1-0}{%
\isakeywordONE{thm}\isamarkupfalse%
\ c{\isadigit{3}}{\isacharunderscore}{\kern0pt}nd{\isacharunderscore}{\kern0pt}cite%
\isanewline%
}%
\SNIP{SIGA-Paper-Statements:thm:c3-nd-cite+1-1}{%
\isa{{\isasymlbrakk}\isaconst{c{\isadigit{3}}{\isacharunderscore}{\kern0pt}exG}\ \isavar{slt}\ \isavar{sR}\ \isavar{E}\ \isavar{ar}\ \isavar{lv}\ \isavar{ante}\ \isavar{X}\ \isavar{kU}\ \isavar{kH}{\isacharsemicolon}{\kern0pt}\ \isaconst{prf{\isacharunderscore}{\kern0pt}derives{\isachardot}{\kern0pt}entails}\ {\isacharparenleft}{\kern0pt}\isaconst{sri{\isacharunderscore}{\kern0pt}host{\isachardot}{\kern0pt}sri{\isacharunderscore}{\kern0pt}derives}\ \isavar{E}\ \isavar{ar}\ \isavar{ante}\ \isavar{X}\ {\isacharparenleft}{\kern0pt}{\isasymlambda}{\isacharunderscore}{\kern0pt}\ {\isacharunderscore}{\kern0pt}{\isachardot}{\kern0pt}\ {\isacharbrackleft}{\kern0pt}{\isacharbrackright}{\kern0pt}{\isacharparenright}{\kern0pt}{\isacharparenright}{\kern0pt}\ \isavar{{\isasymGamma}}\ {\isacharparenleft}{\kern0pt}\isaconst{c{\isadigit{3}}{\isacharunderscore}{\kern0pt}exG{\isachardot}{\kern0pt}c{\isadigit{3}}AllT}\ \isavar{kH}\ \isavar{t}{\isacharparenright}{\kern0pt}{\isacharsemicolon}{\kern0pt}\ \isaconst{prf{\isacharunderscore}{\kern0pt}derives{\isachardot}{\kern0pt}entails}\ {\isacharparenleft}{\kern0pt}\isaconst{sri{\isacharunderscore}{\kern0pt}host{\isachardot}{\kern0pt}sri{\isacharunderscore}{\kern0pt}derives}\ \isavar{E}\ \isavar{ar}\ \isavar{ante}\ \isavar{X}\ {\isacharparenleft}{\kern0pt}{\isasymlambda}{\isacharunderscore}{\kern0pt}\ {\isacharunderscore}{\kern0pt}{\isachardot}{\kern0pt}\ {\isacharbrackleft}{\kern0pt}{\isacharbrackright}{\kern0pt}{\isacharparenright}{\kern0pt}{\isacharparenright}{\kern0pt}\ \isavar{{\isasymGamma}}\ {\isacharparenleft}{\kern0pt}\isavar{t}\ \isactrlbold N{\isacharparenright}{\kern0pt}{\isacharsemicolon}{\kern0pt}\ \isaconst{prf{\isacharunderscore}{\kern0pt}derives{\isachardot}{\kern0pt}entails}\ {\isacharparenleft}{\kern0pt}\isaconst{sri{\isacharunderscore}{\kern0pt}host{\isachardot}{\kern0pt}sri{\isacharunderscore}{\kern0pt}derives}\ \isavar{E}\ \isavar{ar}\ \isavar{ante}\ \isavar{X}\ {\isacharparenleft}{\kern0pt}{\isasymlambda}{\isacharunderscore}{\kern0pt}\ {\isacharunderscore}{\kern0pt}{\isachardot}{\kern0pt}\ {\isacharbrackleft}{\kern0pt}{\isacharbrackright}{\kern0pt}{\isacharparenright}{\kern0pt}{\isacharparenright}{\kern0pt}\ \isavar{{\isasymGamma}}\ {\isacharparenleft}{\kern0pt}\isavar{m}\ \isactrlbold N{\isacharparenright}{\kern0pt}{\isacharsemicolon}{\kern0pt}\ \isaconst{prf{\isacharunderscore}{\kern0pt}derives{\isachardot}{\kern0pt}entails}\ {\isacharparenleft}{\kern0pt}\isaconst{sri{\isacharunderscore}{\kern0pt}host{\isachardot}{\kern0pt}sri{\isacharunderscore}{\kern0pt}derives}\ \isavar{E}\ \isavar{ar}\ \isavar{ante}\ \isavar{X}\ {\isacharparenleft}{\kern0pt}{\isasymlambda}{\isacharunderscore}{\kern0pt}\ {\isacharunderscore}{\kern0pt}{\isachardot}{\kern0pt}\ {\isacharbrackleft}{\kern0pt}{\isacharbrackright}{\kern0pt}{\isacharparenright}{\kern0pt}{\isacharparenright}{\kern0pt}\ \isavar{{\isasymGamma}}\ {\isacharparenleft}{\kern0pt}\isaconst{gapSub}\ {\isacharparenleft}{\kern0pt}\isactrlbold S\ \isavar{m}{\isacharparenright}{\kern0pt}\ {\isacharparenleft}{\kern0pt}\isaconst{cmp}\ \isaconst{length{\isacharunderscore}{\kern0pt}encIdx}\ \isactrlbold {\isasymcdot}\ \isavar{t}\ \isactrlbold {\isasymcdot}\ \isavar{t}{\isacharparenright}{\kern0pt}\ \isactrlbold {\isacharequal}{\kern0pt}\ \isactrlbold {\isadigit{0}}{\isacharparenright}{\kern0pt}{\isacharsemicolon}{\kern0pt}\ \isaconst{prf{\isacharunderscore}{\kern0pt}derives{\isachardot}{\kern0pt}entails}\ {\isacharparenleft}{\kern0pt}\isaconst{sri{\isacharunderscore}{\kern0pt}host{\isachardot}{\kern0pt}sri{\isacharunderscore}{\kern0pt}derives}\ \isavar{E}\ \isavar{ar}\ \isavar{ante}\ \isavar{X}\ {\isacharparenleft}{\kern0pt}{\isasymlambda}{\isacharunderscore}{\kern0pt}\ {\isacharunderscore}{\kern0pt}{\isachardot}{\kern0pt}\ {\isacharbrackleft}{\kern0pt}{\isacharbrackright}{\kern0pt}{\isacharparenright}{\kern0pt}{\isacharparenright}{\kern0pt}\ \isavar{{\isasymGamma}}\ {\isacharparenleft}{\kern0pt}\isaconst{cpFst}\ {\isacharparenleft}{\kern0pt}\isaconst{trmPredR}\ {\isacharparenleft}{\kern0pt}\isaconst{cmp}\ \isaconst{opt{\isacharunderscore}{\kern0pt}hd{\isacharunderscore}{\kern0pt}encIdx}\ \isactrlbold {\isasymcdot}\ \isaconst{lstDrop}\ \isavar{t}\ \isavar{m}\ \isactrlbold {\isasymcdot}\ \isaconst{lstDrop}\ \isavar{t}\ \isavar{m}{\isacharparenright}{\kern0pt}{\isacharparenright}{\kern0pt}\ \isactrlbold {\isacharequal}{\kern0pt}\ \isavar{H}{\isacharparenright}{\kern0pt}{\isacharsemicolon}{\kern0pt}\ \isaconst{prf{\isacharunderscore}{\kern0pt}derives{\isachardot}{\kern0pt}entails}\ {\isacharparenleft}{\kern0pt}\isaconst{sri{\isacharunderscore}{\kern0pt}host{\isachardot}{\kern0pt}sri{\isacharunderscore}{\kern0pt}derives}\ \isavar{E}\ \isavar{ar}\ \isavar{ante}\ \isavar{X}\ {\isacharparenleft}{\kern0pt}{\isasymlambda}{\isacharunderscore}{\kern0pt}\ {\isacharunderscore}{\kern0pt}{\isachardot}{\kern0pt}\ {\isacharbrackleft}{\kern0pt}{\isacharbrackright}{\kern0pt}{\isacharparenright}{\kern0pt}{\isacharparenright}{\kern0pt}\ \isavar{{\isasymGamma}}\ {\isacharparenleft}{\kern0pt}\isavar{z}\ \isactrlbold N{\isacharparenright}{\kern0pt}{\isacharsemicolon}{\kern0pt}\ \isaconst{prf{\isacharunderscore}{\kern0pt}derives{\isachardot}{\kern0pt}entails}\ {\isacharparenleft}{\kern0pt}\isaconst{sri{\isacharunderscore}{\kern0pt}host{\isachardot}{\kern0pt}sri{\isacharunderscore}{\kern0pt}derives}\ \isavar{E}\ \isavar{ar}\ \isavar{ante}\ \isavar{X}\ {\isacharparenleft}{\kern0pt}{\isasymlambda}{\isacharunderscore}{\kern0pt}\ {\isacharunderscore}{\kern0pt}{\isachardot}{\kern0pt}\ {\isacharbrackleft}{\kern0pt}{\isacharbrackright}{\kern0pt}{\isacharparenright}{\kern0pt}{\isacharparenright}{\kern0pt}\ \isavar{{\isasymGamma}}\ {\isacharparenleft}{\kern0pt}\isaconst{fkiGz}\ \isactrlbold {\isasymcdot}\ \isavar{z}{\isacharparenright}{\kern0pt}{\isacharsemicolon}{\kern0pt}\ \isaconst{prf{\isacharunderscore}{\kern0pt}derives{\isachardot}{\kern0pt}entails}\ {\isacharparenleft}{\kern0pt}\isaconst{sri{\isacharunderscore}{\kern0pt}host{\isachardot}{\kern0pt}sri{\isacharunderscore}{\kern0pt}derives}\ \isavar{E}\ \isavar{ar}\ \isavar{ante}\ \isavar{X}\ {\isacharparenleft}{\kern0pt}{\isasymlambda}{\isacharunderscore}{\kern0pt}\ {\isacharunderscore}{\kern0pt}{\isachardot}{\kern0pt}\ {\isacharbrackleft}{\kern0pt}{\isacharbrackright}{\kern0pt}{\isacharparenright}{\kern0pt}{\isacharparenright}{\kern0pt}\ \isavar{{\isasymGamma}}\ {\isacharparenleft}{\kern0pt}\isaconst{cmp}\ \isaconst{allClIdx}\ \isactrlbold {\isasymcdot}\ \isavar{z}\ \isactrlbold {\isasymcdot}\ {\isacharparenleft}{\kern0pt}\isactrlbold S\ \isaconst{trmPredR}\ {\isacharparenleft}{\kern0pt}\isaconst{cmp}\ \isaconst{opt{\isacharunderscore}{\kern0pt}hd{\isacharunderscore}{\kern0pt}encIdx}\ \isactrlbold {\isasymcdot}\ \isaconst{lstDrop}\ \isavar{t}\ \isavar{m}\ \isactrlbold {\isasymcdot}\ \isaconst{lstDrop}\ \isavar{t}\ \isavar{m}{\isacharparenright}{\kern0pt}{\isacharparenright}{\kern0pt}\ \isactrlbold {\isasymnoteq}\ \isactrlbold {\isadigit{0}}{\isacharparenright}{\kern0pt}{\isacharsemicolon}{\kern0pt}\ \isaconst{prf{\isacharunderscore}{\kern0pt}derives{\isachardot}{\kern0pt}entails}\ {\isacharparenleft}{\kern0pt}\isaconst{sri{\isacharunderscore}{\kern0pt}host{\isachardot}{\kern0pt}sri{\isacharunderscore}{\kern0pt}derives}\ \isavar{E}\ \isavar{ar}\ \isavar{ante}\ \isavar{X}\ {\isacharparenleft}{\kern0pt}{\isasymlambda}{\isacharunderscore}{\kern0pt}\ {\isacharunderscore}{\kern0pt}{\isachardot}{\kern0pt}\ {\isacharbrackleft}{\kern0pt}{\isacharbrackright}{\kern0pt}{\isacharparenright}{\kern0pt}{\isacharparenright}{\kern0pt}\ \isavar{{\isasymGamma}}\ {\isacharparenleft}{\kern0pt}\isaconst{HypT}\ \isaconst{trmTr}\ \isavar{z}\ \isavar{H}{\isacharparenright}{\kern0pt}{\isacharsemicolon}{\kern0pt}\ \isaconst{wft}\ \isavar{t}{\isacharsemicolon}{\kern0pt}\ \isaconst{wft}\ \isavar{m}{\isacharsemicolon}{\kern0pt}\ \isaconst{wft}\ \isavar{z}{\isacharsemicolon}{\kern0pt}\ \isaconst{wft}\ \isavar{H}{\isasymrbrakk}\ {\isasymLongrightarrow}\ \isaconst{prf{\isacharunderscore}{\kern0pt}derives{\isachardot}{\kern0pt}entails}\ {\isacharparenleft}{\kern0pt}\isaconst{sri{\isacharunderscore}{\kern0pt}host{\isachardot}{\kern0pt}sri{\isacharunderscore}{\kern0pt}derives}\ \isavar{E}\ \isavar{ar}\ \isavar{ante}\ \isavar{X}\ {\isacharparenleft}{\kern0pt}{\isasymlambda}{\isacharunderscore}{\kern0pt}\ {\isacharunderscore}{\kern0pt}{\isachardot}{\kern0pt}\ {\isacharbrackleft}{\kern0pt}{\isacharbrackright}{\kern0pt}{\isacharparenright}{\kern0pt}{\isacharparenright}{\kern0pt}\ \isavar{{\isasymGamma}}\ {\isacharparenleft}{\kern0pt}\isaconst{tV}\ \isaconst{trmTr}\ {\isacharparenleft}{\kern0pt}\isaconst{iSubM}\ \isavar{z}\ {\isacharparenleft}{\kern0pt}\isaconst{cpSnd}\ {\isacharparenleft}{\kern0pt}\isaconst{trmPredR}\ {\isacharparenleft}{\kern0pt}\isaconst{cmp}\ \isaconst{opt{\isacharunderscore}{\kern0pt}hd{\isacharunderscore}{\kern0pt}encIdx}\ \isactrlbold {\isasymcdot}\ \isaconst{lstDrop}\ \isavar{t}\ \isavar{m}\ \isactrlbold {\isasymcdot}\ \isaconst{lstDrop}\ \isavar{t}\ \isavar{m}{\isacharparenright}{\kern0pt}{\isacharparenright}{\kern0pt}{\isacharparenright}{\kern0pt}{\isacharparenright}{\kern0pt}\ {\isacharparenleft}{\kern0pt}\isactrlbold n\isaconst{Suc}\ {\isadigit{0}}{\isacharparenright}{\kern0pt}{\isacharparenright}{\kern0pt}}%
}%
\SNIP{SIGA-Paper-Statements:thm:c3-det+1-0}{%
\isakeywordONE{thm}\isamarkupfalse%
\ c{\isadigit{3}}{\isacharunderscore}{\kern0pt}det%
\isanewline%
}%
\SNIP{SIGA-Paper-Statements:thm:c3-det+1-1}{%
\isa{{\isasymlbrakk}\isaconst{c{\isadigit{3}}{\isacharunderscore}{\kern0pt}exG}\ \isavar{slt}\ \isavar{sR}\ \isavar{E}\ \isavar{ar}\ \isavar{lv}\ \isavar{ante}\ \isavar{X}\ \isavar{kU}\ \isavar{kH}{\isacharsemicolon}{\kern0pt}\ \isaconst{prf{\isacharunderscore}{\kern0pt}derives{\isachardot}{\kern0pt}entails}\ {\isacharparenleft}{\kern0pt}\isaconst{sri{\isacharunderscore}{\kern0pt}host{\isachardot}{\kern0pt}sri{\isacharunderscore}{\kern0pt}derives}\ \isavar{E}\ \isavar{ar}\ \isavar{ante}\ \isavar{X}\ {\isacharparenleft}{\kern0pt}{\isasymlambda}{\isacharunderscore}{\kern0pt}\ {\isacharunderscore}{\kern0pt}{\isachardot}{\kern0pt}\ {\isacharbrackleft}{\kern0pt}{\isacharbrackright}{\kern0pt}{\isacharparenright}{\kern0pt}{\isacharparenright}{\kern0pt}\ \isavar{{\isasymGamma}}\ {\isacharparenleft}{\kern0pt}\isaconst{trmTr}\ \isactrlbold {\isasymcdot}\ \isavar{j}{\isacharparenright}{\kern0pt}{\isacharsemicolon}{\kern0pt}\ \isaconst{prf{\isacharunderscore}{\kern0pt}derives{\isachardot}{\kern0pt}entails}\ {\isacharparenleft}{\kern0pt}\isaconst{sri{\isacharunderscore}{\kern0pt}host{\isachardot}{\kern0pt}sri{\isacharunderscore}{\kern0pt}derives}\ \isavar{E}\ \isavar{ar}\ \isavar{ante}\ \isavar{X}\ {\isacharparenleft}{\kern0pt}{\isasymlambda}{\isacharunderscore}{\kern0pt}\ {\isacharunderscore}{\kern0pt}{\isachardot}{\kern0pt}\ {\isacharbrackleft}{\kern0pt}{\isacharbrackright}{\kern0pt}{\isacharparenright}{\kern0pt}{\isacharparenright}{\kern0pt}\ \isavar{{\isasymGamma}}\ {\isacharparenleft}{\kern0pt}\isavar{j}\ \isactrlbold N{\isacharparenright}{\kern0pt}{\isacharsemicolon}{\kern0pt}\ \isaconst{wft}\ \isavar{j}{\isasymrbrakk}\ {\isasymLongrightarrow}\ \isaconst{prf{\isacharunderscore}{\kern0pt}derives{\isachardot}{\kern0pt}entails}\ {\isacharparenleft}{\kern0pt}\isaconst{sri{\isacharunderscore}{\kern0pt}host{\isachardot}{\kern0pt}sri{\isacharunderscore}{\kern0pt}derives}\ \isavar{E}\ \isavar{ar}\ \isavar{ante}\ \isavar{X}\ {\isacharparenleft}{\kern0pt}{\isasymlambda}{\isacharunderscore}{\kern0pt}\ {\isacharunderscore}{\kern0pt}{\isachardot}{\kern0pt}\ {\isacharbrackleft}{\kern0pt}{\isacharbrackright}{\kern0pt}{\isacharparenright}{\kern0pt}{\isacharparenright}{\kern0pt}\ \isavar{{\isasymGamma}}\ {\isacharparenleft}{\kern0pt}\isaconst{bsub}\ \isavar{j}\ \isaconst{trDetM}{\isacharparenright}{\kern0pt}}%
}%
\SNIP{SIGA-Paper-Statements:thm:c3-D-det+1-0}{%
\isakeywordONE{thm}\isamarkupfalse%
\ c{\isadigit{3}}{\isacharunderscore}{\kern0pt}D{\isacharunderscore}{\kern0pt}det%
\isanewline%
}%
\SNIP{SIGA-Paper-Statements:thm:c3-D-det+1-1}{%
\isa{{\isasymlbrakk}\isaconst{c{\isadigit{3}}{\isacharunderscore}{\kern0pt}exG}\ \isavar{slt}\ \isavar{sR}\ \isavar{E}\ \isavar{ar}\ \isavar{lv}\ \isavar{ante}\ \isavar{X}\ \isavar{kU}\ \isavar{kH}{\isacharsemicolon}{\kern0pt}\ \isaconst{prf{\isacharunderscore}{\kern0pt}derives{\isachardot}{\kern0pt}entails}\ {\isacharparenleft}{\kern0pt}\isaconst{sri{\isacharunderscore}{\kern0pt}host{\isachardot}{\kern0pt}sri{\isacharunderscore}{\kern0pt}derives}\ \isavar{E}\ \isavar{ar}\ \isavar{ante}\ \isavar{X}\ {\isacharparenleft}{\kern0pt}{\isasymlambda}{\isacharunderscore}{\kern0pt}\ {\isacharunderscore}{\kern0pt}{\isachardot}{\kern0pt}\ {\isacharbrackleft}{\kern0pt}{\isacharbrackright}{\kern0pt}{\isacharparenright}{\kern0pt}{\isacharparenright}{\kern0pt}\ \isavar{{\isasymGamma}}\ {\isacharparenleft}{\kern0pt}\isavar{c}\ \isactrlbold N{\isacharparenright}{\kern0pt}{\isacharsemicolon}{\kern0pt}\ \isaconst{prf{\isacharunderscore}{\kern0pt}derives{\isachardot}{\kern0pt}entails}\ {\isacharparenleft}{\kern0pt}\isaconst{sri{\isacharunderscore}{\kern0pt}host{\isachardot}{\kern0pt}sri{\isacharunderscore}{\kern0pt}derives}\ \isavar{E}\ \isavar{ar}\ \isavar{ante}\ \isavar{X}\ {\isacharparenleft}{\kern0pt}{\isasymlambda}{\isacharunderscore}{\kern0pt}\ {\isacharunderscore}{\kern0pt}{\isachardot}{\kern0pt}\ {\isacharbrackleft}{\kern0pt}{\isacharbrackright}{\kern0pt}{\isacharparenright}{\kern0pt}{\isacharparenright}{\kern0pt}\ \isavar{{\isasymGamma}}\ {\isacharparenleft}{\kern0pt}\isavar{v}\ \isactrlbold N{\isacharparenright}{\kern0pt}{\isacharsemicolon}{\kern0pt}\ \isaconst{prf{\isacharunderscore}{\kern0pt}derives{\isachardot}{\kern0pt}entails}\ {\isacharparenleft}{\kern0pt}\isaconst{sri{\isacharunderscore}{\kern0pt}host{\isachardot}{\kern0pt}sri{\isacharunderscore}{\kern0pt}derives}\ \isavar{E}\ \isavar{ar}\ \isavar{ante}\ \isavar{X}\ {\isacharparenleft}{\kern0pt}{\isasymlambda}{\isacharunderscore}{\kern0pt}\ {\isacharunderscore}{\kern0pt}{\isachardot}{\kern0pt}\ {\isacharbrackleft}{\kern0pt}{\isacharbrackright}{\kern0pt}{\isacharparenright}{\kern0pt}{\isacharparenright}{\kern0pt}\ \isavar{{\isasymGamma}}\ {\isacharparenleft}{\kern0pt}\isavar{w}\ \isactrlbold N{\isacharparenright}{\kern0pt}{\isacharsemicolon}{\kern0pt}\ \isaconst{prf{\isacharunderscore}{\kern0pt}derives{\isachardot}{\kern0pt}entails}\ {\isacharparenleft}{\kern0pt}\isaconst{sri{\isacharunderscore}{\kern0pt}host{\isachardot}{\kern0pt}sri{\isacharunderscore}{\kern0pt}derives}\ \isavar{E}\ \isavar{ar}\ \isavar{ante}\ \isavar{X}\ {\isacharparenleft}{\kern0pt}{\isasymlambda}{\isacharunderscore}{\kern0pt}\ {\isacharunderscore}{\kern0pt}{\isachardot}{\kern0pt}\ {\isacharbrackleft}{\kern0pt}{\isacharbrackright}{\kern0pt}{\isacharparenright}{\kern0pt}{\isacharparenright}{\kern0pt}\ \isavar{{\isasymGamma}}\ {\isacharparenleft}{\kern0pt}\isaconst{tV}\ \isaconst{trmTr}\ \isavar{c}\ \isavar{v}{\isacharparenright}{\kern0pt}{\isacharsemicolon}{\kern0pt}\ \isaconst{prf{\isacharunderscore}{\kern0pt}derives{\isachardot}{\kern0pt}entails}\ {\isacharparenleft}{\kern0pt}\isaconst{sri{\isacharunderscore}{\kern0pt}host{\isachardot}{\kern0pt}sri{\isacharunderscore}{\kern0pt}derives}\ \isavar{E}\ \isavar{ar}\ \isavar{ante}\ \isavar{X}\ {\isacharparenleft}{\kern0pt}{\isasymlambda}{\isacharunderscore}{\kern0pt}\ {\isacharunderscore}{\kern0pt}{\isachardot}{\kern0pt}\ {\isacharbrackleft}{\kern0pt}{\isacharbrackright}{\kern0pt}{\isacharparenright}{\kern0pt}{\isacharparenright}{\kern0pt}\ \isavar{{\isasymGamma}}\ {\isacharparenleft}{\kern0pt}\isaconst{tV}\ \isaconst{trmTr}\ \isavar{c}\ \isavar{w}{\isacharparenright}{\kern0pt}{\isacharsemicolon}{\kern0pt}\ \isaconst{wft}\ \isavar{c}{\isacharsemicolon}{\kern0pt}\ \isaconst{wft}\ \isavar{v}{\isacharsemicolon}{\kern0pt}\ \isaconst{wft}\ \isavar{w}{\isasymrbrakk}\ {\isasymLongrightarrow}\ \isaconst{prf{\isacharunderscore}{\kern0pt}derives{\isachardot}{\kern0pt}entails}\ {\isacharparenleft}{\kern0pt}\isaconst{sri{\isacharunderscore}{\kern0pt}host{\isachardot}{\kern0pt}sri{\isacharunderscore}{\kern0pt}derives}\ \isavar{E}\ \isavar{ar}\ \isavar{ante}\ \isavar{X}\ {\isacharparenleft}{\kern0pt}{\isasymlambda}{\isacharunderscore}{\kern0pt}\ {\isacharunderscore}{\kern0pt}{\isachardot}{\kern0pt}\ {\isacharbrackleft}{\kern0pt}{\isacharbrackright}{\kern0pt}{\isacharparenright}{\kern0pt}{\isacharparenright}{\kern0pt}\ \isavar{{\isasymGamma}}\ {\isacharparenleft}{\kern0pt}\isavar{w}\ \isactrlbold {\isacharequal}{\kern0pt}\ \isavar{v}{\isacharparenright}{\kern0pt}}%
}%
\SNIP{SIGA-Paper-Statements:thm:c3-H-fwd+1-0}{%
\isakeywordONE{thm}\isamarkupfalse%
\ c{\isadigit{3}}{\isacharunderscore}{\kern0pt}H{\isacharunderscore}{\kern0pt}fwd%
\isanewline%
}%
\SNIP{SIGA-Paper-Statements:thm:c3-H-fwd+1-1}{%
\isa{{\isasymlbrakk}\isaconst{c{\isadigit{3}}{\isacharunderscore}{\kern0pt}exG}\ \isavar{slt}\ \isavar{sR}\ \isavar{E}\ \isavar{ar}\ \isavar{lv}\ \isavar{ante}\ \isavar{X}\ \isavar{kU}\ \isavar{kH}{\isacharsemicolon}{\kern0pt}\ \isaconst{prf{\isacharunderscore}{\kern0pt}derives{\isachardot}{\kern0pt}entails}\ {\isacharparenleft}{\kern0pt}\isaconst{sri{\isacharunderscore}{\kern0pt}host{\isachardot}{\kern0pt}sri{\isacharunderscore}{\kern0pt}derives}\ \isavar{E}\ \isavar{ar}\ \isavar{ante}\ \isavar{X}\ {\isacharparenleft}{\kern0pt}{\isasymlambda}{\isacharunderscore}{\kern0pt}\ {\isacharunderscore}{\kern0pt}{\isachardot}{\kern0pt}\ {\isacharbrackleft}{\kern0pt}{\isacharbrackright}{\kern0pt}{\isacharparenright}{\kern0pt}{\isacharparenright}{\kern0pt}\ \isavar{{\isasymGamma}}\ {\isacharparenleft}{\kern0pt}\isavar{c}\ \isactrlbold N{\isacharparenright}{\kern0pt}{\isacharsemicolon}{\kern0pt}\ \isaconst{prf{\isacharunderscore}{\kern0pt}derives{\isachardot}{\kern0pt}entails}\ {\isacharparenleft}{\kern0pt}\isaconst{sri{\isacharunderscore}{\kern0pt}host{\isachardot}{\kern0pt}sri{\isacharunderscore}{\kern0pt}derives}\ \isavar{E}\ \isavar{ar}\ \isavar{ante}\ \isavar{X}\ {\isacharparenleft}{\kern0pt}{\isasymlambda}{\isacharunderscore}{\kern0pt}\ {\isacharunderscore}{\kern0pt}{\isachardot}{\kern0pt}\ {\isacharbrackleft}{\kern0pt}{\isacharbrackright}{\kern0pt}{\isacharparenright}{\kern0pt}{\isacharparenright}{\kern0pt}\ \isavar{{\isasymGamma}}\ {\isacharparenleft}{\kern0pt}\isavar{c{\isacharprime}{\kern0pt}}\ \isactrlbold N{\isacharparenright}{\kern0pt}{\isacharsemicolon}{\kern0pt}\ \isaconst{prf{\isacharunderscore}{\kern0pt}derives{\isachardot}{\kern0pt}entails}\ {\isacharparenleft}{\kern0pt}\isaconst{sri{\isacharunderscore}{\kern0pt}host{\isachardot}{\kern0pt}sri{\isacharunderscore}{\kern0pt}derives}\ \isavar{E}\ \isavar{ar}\ \isavar{ante}\ \isavar{X}\ {\isacharparenleft}{\kern0pt}{\isasymlambda}{\isacharunderscore}{\kern0pt}\ {\isacharunderscore}{\kern0pt}{\isachardot}{\kern0pt}\ {\isacharbrackleft}{\kern0pt}{\isacharbrackright}{\kern0pt}{\isacharparenright}{\kern0pt}{\isacharparenright}{\kern0pt}\ \isavar{{\isasymGamma}}\ {\isacharparenleft}{\kern0pt}\isavar{r}\ \isactrlbold N{\isacharparenright}{\kern0pt}{\isacharsemicolon}{\kern0pt}\ \isaconst{prf{\isacharunderscore}{\kern0pt}derives{\isachardot}{\kern0pt}entails}\ {\isacharparenleft}{\kern0pt}\isaconst{sri{\isacharunderscore}{\kern0pt}host{\isachardot}{\kern0pt}sri{\isacharunderscore}{\kern0pt}derives}\ \isavar{E}\ \isavar{ar}\ \isavar{ante}\ \isavar{X}\ {\isacharparenleft}{\kern0pt}{\isasymlambda}{\isacharunderscore}{\kern0pt}\ {\isacharunderscore}{\kern0pt}{\isachardot}{\kern0pt}\ {\isacharbrackleft}{\kern0pt}{\isacharbrackright}{\kern0pt}{\isacharparenright}{\kern0pt}{\isacharparenright}{\kern0pt}\ \isavar{{\isasymGamma}}\ {\isacharparenleft}{\kern0pt}\isaconst{cpFst}\ {\isacharparenleft}{\kern0pt}\isaconst{trmPredR}\ {\isacharparenleft}{\kern0pt}\isaconst{cmp}\ \isaconst{headRedXIdx}\ \isactrlbold {\isasymcdot}\ \isactrlbold {\isadigit{0}}\ \isactrlbold {\isasymcdot}\ \isaconst{cpPair}\ \isactrlbold {\isadigit{0}}\ \isavar{c}{\isacharparenright}{\kern0pt}{\isacharparenright}{\kern0pt}\ \isactrlbold {\isacharequal}{\kern0pt}\ \isactrlbold S\ \isavar{c{\isacharprime}{\kern0pt}}{\isacharparenright}{\kern0pt}{\isacharsemicolon}{\kern0pt}\ \isaconst{prf{\isacharunderscore}{\kern0pt}derives{\isachardot}{\kern0pt}entails}\ {\isacharparenleft}{\kern0pt}\isaconst{sri{\isacharunderscore}{\kern0pt}host{\isachardot}{\kern0pt}sri{\isacharunderscore}{\kern0pt}derives}\ \isavar{E}\ \isavar{ar}\ \isavar{ante}\ \isavar{X}\ {\isacharparenleft}{\kern0pt}{\isasymlambda}{\isacharunderscore}{\kern0pt}\ {\isacharunderscore}{\kern0pt}{\isachardot}{\kern0pt}\ {\isacharbrackleft}{\kern0pt}{\isacharbrackright}{\kern0pt}{\isacharparenright}{\kern0pt}{\isacharparenright}{\kern0pt}\ \isavar{{\isasymGamma}}\ {\isacharparenleft}{\kern0pt}\isaconst{tV}\ \isaconst{trmTr}\ \isavar{c}\ \isavar{r}{\isacharparenright}{\kern0pt}{\isacharsemicolon}{\kern0pt}\ \isaconst{wft}\ \isavar{c}{\isacharsemicolon}{\kern0pt}\ \isaconst{wft}\ \isavar{c{\isacharprime}{\kern0pt}}{\isacharsemicolon}{\kern0pt}\ \isaconst{wft}\ \isavar{r}{\isasymrbrakk}\ {\isasymLongrightarrow}\ \isaconst{prf{\isacharunderscore}{\kern0pt}derives{\isachardot}{\kern0pt}entails}\ {\isacharparenleft}{\kern0pt}\isaconst{sri{\isacharunderscore}{\kern0pt}host{\isachardot}{\kern0pt}sri{\isacharunderscore}{\kern0pt}derives}\ \isavar{E}\ \isavar{ar}\ \isavar{ante}\ \isavar{X}\ {\isacharparenleft}{\kern0pt}{\isasymlambda}{\isacharunderscore}{\kern0pt}\ {\isacharunderscore}{\kern0pt}{\isachardot}{\kern0pt}\ {\isacharbrackleft}{\kern0pt}{\isacharbrackright}{\kern0pt}{\isacharparenright}{\kern0pt}{\isacharparenright}{\kern0pt}\ \isavar{{\isasymGamma}}\ {\isacharparenleft}{\kern0pt}\isaconst{tV}\ \isaconst{trmTr}\ \isavar{c{\isacharprime}{\kern0pt}}\ \isavar{r}{\isacharparenright}{\kern0pt}}%
}%
\SNIP{SIGA-Paper-Statements:thm:c3-H-bwd+1-0}{%
\isakeywordONE{thm}\isamarkupfalse%
\ c{\isadigit{3}}{\isacharunderscore}{\kern0pt}H{\isacharunderscore}{\kern0pt}bwd%
\isanewline%
}%
\SNIP{SIGA-Paper-Statements:thm:c3-H-bwd+1-1}{%
\isa{{\isasymlbrakk}\isaconst{c{\isadigit{3}}{\isacharunderscore}{\kern0pt}exG}\ \isavar{slt}\ \isavar{sR}\ \isavar{E}\ \isavar{ar}\ \isavar{lv}\ \isavar{ante}\ \isavar{X}\ \isavar{kU}\ \isavar{kH}{\isacharsemicolon}{\kern0pt}\ \isaconst{wfcW}\ {\isacharparenleft}{\kern0pt}\isaconst{wftx}\ \isavar{E}{\isacharparenright}{\kern0pt}\ \isavar{{\isasymGamma}}{\isacharsemicolon}{\kern0pt}\ \isaconst{sri{\isacharunderscore}{\kern0pt}host{\isachardot}{\kern0pt}sgv{\isacharunderscore}{\kern0pt}entR}\ \isavar{E}\ \isavar{ar}\ \isavar{ante}\ \isavar{X}\ {\isacharparenleft}{\kern0pt}{\isasymlambda}{\isacharunderscore}{\kern0pt}\ {\isacharunderscore}{\kern0pt}{\isachardot}{\kern0pt}\ {\isacharbrackleft}{\kern0pt}{\isacharbrackright}{\kern0pt}{\isacharparenright}{\kern0pt}\ \isavar{{\isasymGamma}}\ {\isacharparenleft}{\kern0pt}\isavar{c}\ \isactrlbold N{\isacharparenright}{\kern0pt}{\isacharsemicolon}{\kern0pt}\ \isaconst{sri{\isacharunderscore}{\kern0pt}host{\isachardot}{\kern0pt}sgv{\isacharunderscore}{\kern0pt}entR}\ \isavar{E}\ \isavar{ar}\ \isavar{ante}\ \isavar{X}\ {\isacharparenleft}{\kern0pt}{\isasymlambda}{\isacharunderscore}{\kern0pt}\ {\isacharunderscore}{\kern0pt}{\isachardot}{\kern0pt}\ {\isacharbrackleft}{\kern0pt}{\isacharbrackright}{\kern0pt}{\isacharparenright}{\kern0pt}\ \isavar{{\isasymGamma}}\ {\isacharparenleft}{\kern0pt}\isavar{c{\isacharprime}{\kern0pt}}\ \isactrlbold N{\isacharparenright}{\kern0pt}{\isacharsemicolon}{\kern0pt}\ \isaconst{sri{\isacharunderscore}{\kern0pt}host{\isachardot}{\kern0pt}sgv{\isacharunderscore}{\kern0pt}entR}\ \isavar{E}\ \isavar{ar}\ \isavar{ante}\ \isavar{X}\ {\isacharparenleft}{\kern0pt}{\isasymlambda}{\isacharunderscore}{\kern0pt}\ {\isacharunderscore}{\kern0pt}{\isachardot}{\kern0pt}\ {\isacharbrackleft}{\kern0pt}{\isacharbrackright}{\kern0pt}{\isacharparenright}{\kern0pt}\ \isavar{{\isasymGamma}}\ {\isacharparenleft}{\kern0pt}\isavar{r}\ \isactrlbold N{\isacharparenright}{\kern0pt}{\isacharsemicolon}{\kern0pt}\ \isaconst{prf{\isacharunderscore}{\kern0pt}derives{\isachardot}{\kern0pt}entails}\ {\isacharparenleft}{\kern0pt}\isaconst{sri{\isacharunderscore}{\kern0pt}host{\isachardot}{\kern0pt}sri{\isacharunderscore}{\kern0pt}derives}\ \isavar{E}\ \isavar{ar}\ \isavar{ante}\ \isavar{X}\ {\isacharparenleft}{\kern0pt}{\isasymlambda}{\isacharunderscore}{\kern0pt}\ {\isacharunderscore}{\kern0pt}{\isachardot}{\kern0pt}\ {\isacharbrackleft}{\kern0pt}{\isacharbrackright}{\kern0pt}{\isacharparenright}{\kern0pt}{\isacharparenright}{\kern0pt}\ \isavar{{\isasymGamma}}\ {\isacharparenleft}{\kern0pt}\isaconst{iIsCode}\ \isavar{c}\ \isactrlbold {\isasymnoteq}\ \isactrlbold {\isadigit{0}}{\isacharparenright}{\kern0pt}{\isacharsemicolon}{\kern0pt}\ \isaconst{prf{\isacharunderscore}{\kern0pt}derives{\isachardot}{\kern0pt}entails}\ {\isacharparenleft}{\kern0pt}\isaconst{sri{\isacharunderscore}{\kern0pt}host{\isachardot}{\kern0pt}sri{\isacharunderscore}{\kern0pt}derives}\ \isavar{E}\ \isavar{ar}\ \isavar{ante}\ \isavar{X}\ {\isacharparenleft}{\kern0pt}{\isasymlambda}{\isacharunderscore}{\kern0pt}\ {\isacharunderscore}{\kern0pt}{\isachardot}{\kern0pt}\ {\isacharbrackleft}{\kern0pt}{\isacharbrackright}{\kern0pt}{\isacharparenright}{\kern0pt}{\isacharparenright}{\kern0pt}\ \isavar{{\isasymGamma}}\ {\isacharparenleft}{\kern0pt}\isaconst{cpFst}\ {\isacharparenleft}{\kern0pt}\isaconst{trmPredR}\ {\isacharparenleft}{\kern0pt}\isaconst{cmp}\ \isaconst{headRedXIdx}\ \isactrlbold {\isasymcdot}\ \isactrlbold {\isadigit{0}}\ \isactrlbold {\isasymcdot}\ \isaconst{cpPair}\ \isactrlbold {\isadigit{0}}\ \isavar{c}{\isacharparenright}{\kern0pt}{\isacharparenright}{\kern0pt}\ \isactrlbold {\isacharequal}{\kern0pt}\ \isactrlbold S\ \isavar{c{\isacharprime}{\kern0pt}}{\isacharparenright}{\kern0pt}{\isacharsemicolon}{\kern0pt}\ \isaconst{prf{\isacharunderscore}{\kern0pt}derives{\isachardot}{\kern0pt}entails}\ {\isacharparenleft}{\kern0pt}\isaconst{sri{\isacharunderscore}{\kern0pt}host{\isachardot}{\kern0pt}sri{\isacharunderscore}{\kern0pt}derives}\ \isavar{E}\ \isavar{ar}\ \isavar{ante}\ \isavar{X}\ {\isacharparenleft}{\kern0pt}{\isasymlambda}{\isacharunderscore}{\kern0pt}\ {\isacharunderscore}{\kern0pt}{\isachardot}{\kern0pt}\ {\isacharbrackleft}{\kern0pt}{\isacharbrackright}{\kern0pt}{\isacharparenright}{\kern0pt}{\isacharparenright}{\kern0pt}\ \isavar{{\isasymGamma}}\ {\isacharparenleft}{\kern0pt}\isaconst{trmTr}\ \isactrlbold {\isasymcdot}\ \isaconst{trP}\ \isactrlbold {\isadigit{0}}\ \isavar{c{\isacharprime}{\kern0pt}}\ \isavar{r}{\isacharparenright}{\kern0pt}{\isasymrbrakk}\ {\isasymLongrightarrow}\ \isaconst{prf{\isacharunderscore}{\kern0pt}derives{\isachardot}{\kern0pt}entails}\ {\isacharparenleft}{\kern0pt}\isaconst{sri{\isacharunderscore}{\kern0pt}host{\isachardot}{\kern0pt}sri{\isacharunderscore}{\kern0pt}derives}\ \isavar{E}\ \isavar{ar}\ \isavar{ante}\ \isavar{X}\ {\isacharparenleft}{\kern0pt}{\isasymlambda}{\isacharunderscore}{\kern0pt}\ {\isacharunderscore}{\kern0pt}{\isachardot}{\kern0pt}\ {\isacharbrackleft}{\kern0pt}{\isacharbrackright}{\kern0pt}{\isacharparenright}{\kern0pt}{\isacharparenright}{\kern0pt}\ \isavar{{\isasymGamma}}\ {\isacharparenleft}{\kern0pt}\isaconst{trmTr}\ \isactrlbold {\isasymcdot}\ \isaconst{trP}\ \isactrlbold {\isadigit{0}}\ \isavar{c}\ \isavar{r}{\isacharparenright}{\kern0pt}}%
}%
\SNIP{SIGA-Paper-Statements:thm:c3-hb-all+1-0}{%
\isakeywordONE{thm}\isamarkupfalse%
\ c{\isadigit{3}}{\isacharunderscore}{\kern0pt}hb{\isacharunderscore}{\kern0pt}all%
\isanewline%
}%
\SNIP{SIGA-Paper-Statements:thm:c3-hb-all+1-1}{%
\isa{{\isasymlbrakk}\isaconst{c{\isadigit{3}}{\isacharunderscore}{\kern0pt}exG}\ \isavar{slt}\ \isavar{sR}\ \isavar{E}\ \isavar{ar}\ \isavar{lv}\ \isavar{ante}\ \isavar{X}\ \isavar{kU}\ \isavar{kH}{\isacharsemicolon}{\kern0pt}\ \isaconst{wfcW}\ {\isacharparenleft}{\kern0pt}\isaconst{wftx}\ \isavar{E}{\isacharparenright}{\kern0pt}\ \isavar{{\isasymGamma}}{\isacharsemicolon}{\kern0pt}\ \isaconst{sri{\isacharunderscore}{\kern0pt}host{\isachardot}{\kern0pt}sgv{\isacharunderscore}{\kern0pt}entR}\ \isavar{E}\ \isavar{ar}\ \isavar{ante}\ \isavar{X}\ {\isacharparenleft}{\kern0pt}{\isasymlambda}{\isacharunderscore}{\kern0pt}\ {\isacharunderscore}{\kern0pt}{\isachardot}{\kern0pt}\ {\isacharbrackleft}{\kern0pt}{\isacharbrackright}{\kern0pt}{\isacharparenright}{\kern0pt}\ \isavar{{\isasymGamma}}\ {\isacharparenleft}{\kern0pt}\isavar{z}\ \isactrlbold N{\isacharparenright}{\kern0pt}{\isasymrbrakk}\ {\isasymLongrightarrow}\ \isaconst{prf{\isacharunderscore}{\kern0pt}derives{\isachardot}{\kern0pt}entails}\ {\isacharparenleft}{\kern0pt}\isaconst{sri{\isacharunderscore}{\kern0pt}host{\isachardot}{\kern0pt}sri{\isacharunderscore}{\kern0pt}derives}\ \isavar{E}\ \isavar{ar}\ \isavar{ante}\ \isavar{X}\ {\isacharparenleft}{\kern0pt}{\isasymlambda}{\isacharunderscore}{\kern0pt}\ {\isacharunderscore}{\kern0pt}{\isachardot}{\kern0pt}\ {\isacharbrackleft}{\kern0pt}{\isacharbrackright}{\kern0pt}{\isacharparenright}{\kern0pt}{\isacharparenright}{\kern0pt}\ \isavar{{\isasymGamma}}\ {\isacharparenleft}{\kern0pt}\isaconst{c{\isadigit{3}}{\isacharunderscore}{\kern0pt}exG{\isachardot}{\kern0pt}c{\isadigit{3}}HbM}\ \isavar{kU}\ \isavar{z}{\isacharparenright}{\kern0pt}}%
}%
\SNIP{SIGA-Paper-Statements:thm:c3-C-swap+1-0}{%
\isakeywordONE{thm}\isamarkupfalse%
\ c{\isadigit{3}}{\isacharunderscore}{\kern0pt}C{\isacharunderscore}{\kern0pt}swap%
\isanewline%
}%
\SNIP{SIGA-Paper-Statements:thm:c3-C-swap+1-1}{%
\isa{{\isasymlbrakk}\isaconst{c{\isadigit{3}}{\isacharunderscore}{\kern0pt}exG}\ \isavar{slt}\ \isavar{sR}\ \isavar{E}\ \isavar{ar}\ \isavar{lv}\ \isavar{ante}\ \isavar{X}\ \isavar{kU}\ \isavar{kH}{\isacharsemicolon}{\kern0pt}\ \isaconst{prf{\isacharunderscore}{\kern0pt}derives{\isachardot}{\kern0pt}entails}\ {\isacharparenleft}{\kern0pt}\isaconst{sri{\isacharunderscore}{\kern0pt}host{\isachardot}{\kern0pt}sri{\isacharunderscore}{\kern0pt}derives}\ \isavar{E}\ \isavar{ar}\ \isavar{ante}\ \isavar{X}\ {\isacharparenleft}{\kern0pt}{\isasymlambda}{\isacharunderscore}{\kern0pt}\ {\isacharunderscore}{\kern0pt}{\isachardot}{\kern0pt}\ {\isacharbrackleft}{\kern0pt}{\isacharbrackright}{\kern0pt}{\isacharparenright}{\kern0pt}{\isacharparenright}{\kern0pt}\ \isavar{{\isasymGamma}}\ {\isacharparenleft}{\kern0pt}\isavar{z}\ \isactrlbold N{\isacharparenright}{\kern0pt}{\isacharsemicolon}{\kern0pt}\ \isaconst{prf{\isacharunderscore}{\kern0pt}derives{\isachardot}{\kern0pt}entails}\ {\isacharparenleft}{\kern0pt}\isaconst{sri{\isacharunderscore}{\kern0pt}host{\isachardot}{\kern0pt}sri{\isacharunderscore}{\kern0pt}derives}\ \isavar{E}\ \isavar{ar}\ \isavar{ante}\ \isavar{X}\ {\isacharparenleft}{\kern0pt}{\isasymlambda}{\isacharunderscore}{\kern0pt}\ {\isacharunderscore}{\kern0pt}{\isachardot}{\kern0pt}\ {\isacharbrackleft}{\kern0pt}{\isacharbrackright}{\kern0pt}{\isacharparenright}{\kern0pt}{\isacharparenright}{\kern0pt}\ \isavar{{\isasymGamma}}\ {\isacharparenleft}{\kern0pt}\isavar{ka}\ \isactrlbold N{\isacharparenright}{\kern0pt}{\isacharsemicolon}{\kern0pt}\ \isaconst{prf{\isacharunderscore}{\kern0pt}derives{\isachardot}{\kern0pt}entails}\ {\isacharparenleft}{\kern0pt}\isaconst{sri{\isacharunderscore}{\kern0pt}host{\isachardot}{\kern0pt}sri{\isacharunderscore}{\kern0pt}derives}\ \isavar{E}\ \isavar{ar}\ \isavar{ante}\ \isavar{X}\ {\isacharparenleft}{\kern0pt}{\isasymlambda}{\isacharunderscore}{\kern0pt}\ {\isacharunderscore}{\kern0pt}{\isachardot}{\kern0pt}\ {\isacharbrackleft}{\kern0pt}{\isacharbrackright}{\kern0pt}{\isacharparenright}{\kern0pt}{\isacharparenright}{\kern0pt}\ \isavar{{\isasymGamma}}\ {\isacharparenleft}{\kern0pt}\isavar{c}\ \isactrlbold N{\isacharparenright}{\kern0pt}{\isacharsemicolon}{\kern0pt}\ \isaconst{prf{\isacharunderscore}{\kern0pt}derives{\isachardot}{\kern0pt}entails}\ {\isacharparenleft}{\kern0pt}\isaconst{sri{\isacharunderscore}{\kern0pt}host{\isachardot}{\kern0pt}sri{\isacharunderscore}{\kern0pt}derives}\ \isavar{E}\ \isavar{ar}\ \isavar{ante}\ \isavar{X}\ {\isacharparenleft}{\kern0pt}{\isasymlambda}{\isacharunderscore}{\kern0pt}\ {\isacharunderscore}{\kern0pt}{\isachardot}{\kern0pt}\ {\isacharbrackleft}{\kern0pt}{\isacharbrackright}{\kern0pt}{\isacharparenright}{\kern0pt}{\isacharparenright}{\kern0pt}\ \isavar{{\isasymGamma}}\ {\isacharparenleft}{\kern0pt}\isavar{a}\ \isactrlbold N{\isacharparenright}{\kern0pt}{\isacharsemicolon}{\kern0pt}\ \isaconst{prf{\isacharunderscore}{\kern0pt}derives{\isachardot}{\kern0pt}entails}\ {\isacharparenleft}{\kern0pt}\isaconst{sri{\isacharunderscore}{\kern0pt}host{\isachardot}{\kern0pt}sri{\isacharunderscore}{\kern0pt}derives}\ \isavar{E}\ \isavar{ar}\ \isavar{ante}\ \isavar{X}\ {\isacharparenleft}{\kern0pt}{\isasymlambda}{\isacharunderscore}{\kern0pt}\ {\isacharunderscore}{\kern0pt}{\isachardot}{\kern0pt}\ {\isacharbrackleft}{\kern0pt}{\isacharbrackright}{\kern0pt}{\isacharparenright}{\kern0pt}{\isacharparenright}{\kern0pt}\ \isavar{{\isasymGamma}}\ {\isacharparenleft}{\kern0pt}\isavar{b}\ \isactrlbold N{\isacharparenright}{\kern0pt}{\isacharsemicolon}{\kern0pt}\ \isaconst{prf{\isacharunderscore}{\kern0pt}derives{\isachardot}{\kern0pt}entails}\ {\isacharparenleft}{\kern0pt}\isaconst{sri{\isacharunderscore}{\kern0pt}host{\isachardot}{\kern0pt}sri{\isacharunderscore}{\kern0pt}derives}\ \isavar{E}\ \isavar{ar}\ \isavar{ante}\ \isavar{X}\ {\isacharparenleft}{\kern0pt}{\isasymlambda}{\isacharunderscore}{\kern0pt}\ {\isacharunderscore}{\kern0pt}{\isachardot}{\kern0pt}\ {\isacharbrackleft}{\kern0pt}{\isacharbrackright}{\kern0pt}{\isacharparenright}{\kern0pt}{\isacharparenright}{\kern0pt}\ \isavar{{\isasymGamma}}\ {\isacharparenleft}{\kern0pt}\isavar{va}\ \isactrlbold N{\isacharparenright}{\kern0pt}{\isacharsemicolon}{\kern0pt}\ \isaconst{prf{\isacharunderscore}{\kern0pt}derives{\isachardot}{\kern0pt}entails}\ {\isacharparenleft}{\kern0pt}\isaconst{sri{\isacharunderscore}{\kern0pt}host{\isachardot}{\kern0pt}sri{\isacharunderscore}{\kern0pt}derives}\ \isavar{E}\ \isavar{ar}\ \isavar{ante}\ \isavar{X}\ {\isacharparenleft}{\kern0pt}{\isasymlambda}{\isacharunderscore}{\kern0pt}\ {\isacharunderscore}{\kern0pt}{\isachardot}{\kern0pt}\ {\isacharbrackleft}{\kern0pt}{\isacharbrackright}{\kern0pt}{\isacharparenright}{\kern0pt}{\isacharparenright}{\kern0pt}\ \isavar{{\isasymGamma}}\ {\isacharparenleft}{\kern0pt}\isavar{r}\ \isactrlbold N{\isacharparenright}{\kern0pt}{\isacharsemicolon}{\kern0pt}\ \isaconst{prf{\isacharunderscore}{\kern0pt}derives{\isachardot}{\kern0pt}entails}\ {\isacharparenleft}{\kern0pt}\isaconst{sri{\isacharunderscore}{\kern0pt}host{\isachardot}{\kern0pt}sri{\isacharunderscore}{\kern0pt}derives}\ \isavar{E}\ \isavar{ar}\ \isavar{ante}\ \isavar{X}\ {\isacharparenleft}{\kern0pt}{\isasymlambda}{\isacharunderscore}{\kern0pt}\ {\isacharunderscore}{\kern0pt}{\isachardot}{\kern0pt}\ {\isacharbrackleft}{\kern0pt}{\isacharbrackright}{\kern0pt}{\isacharparenright}{\kern0pt}{\isacharparenright}{\kern0pt}\ \isavar{{\isasymGamma}}\ {\isacharparenleft}{\kern0pt}\isaconst{sigWfChk}\ \isactrlbold {\isasymcdot}\ \isaconst{updSubM}\ \isavar{z}\ \isavar{ka}\ \isavar{a}{\isacharparenright}{\kern0pt}{\isacharsemicolon}{\kern0pt}\ \isaconst{prf{\isacharunderscore}{\kern0pt}derives{\isachardot}{\kern0pt}entails}\ {\isacharparenleft}{\kern0pt}\isaconst{sri{\isacharunderscore}{\kern0pt}host{\isachardot}{\kern0pt}sri{\isacharunderscore}{\kern0pt}derives}\ \isavar{E}\ \isavar{ar}\ \isavar{ante}\ \isavar{X}\ {\isacharparenleft}{\kern0pt}{\isasymlambda}{\isacharunderscore}{\kern0pt}\ {\isacharunderscore}{\kern0pt}{\isachardot}{\kern0pt}\ {\isacharbrackleft}{\kern0pt}{\isacharbrackright}{\kern0pt}{\isacharparenright}{\kern0pt}{\isacharparenright}{\kern0pt}\ \isavar{{\isasymGamma}}\ {\isacharparenleft}{\kern0pt}\isaconst{sigWfChk}\ \isactrlbold {\isasymcdot}\ \isaconst{updSubM}\ \isavar{z}\ \isavar{ka}\ \isavar{b}{\isacharparenright}{\kern0pt}{\isacharsemicolon}{\kern0pt}\ \isaconst{prf{\isacharunderscore}{\kern0pt}derives{\isachardot}{\kern0pt}entails}\ {\isacharparenleft}{\kern0pt}\isaconst{sri{\isacharunderscore}{\kern0pt}host{\isachardot}{\kern0pt}sri{\isacharunderscore}{\kern0pt}derives}\ \isavar{E}\ \isavar{ar}\ \isavar{ante}\ \isavar{X}\ {\isacharparenleft}{\kern0pt}{\isasymlambda}{\isacharunderscore}{\kern0pt}\ {\isacharunderscore}{\kern0pt}{\isachardot}{\kern0pt}\ {\isacharbrackleft}{\kern0pt}{\isacharbrackright}{\kern0pt}{\isacharparenright}{\kern0pt}{\isacharparenright}{\kern0pt}\ \isavar{{\isasymGamma}}\ {\isacharparenleft}{\kern0pt}\isaconst{iWft}\ \isavar{c}\ \isactrlbold {\isasymnoteq}\ \isactrlbold {\isadigit{0}}{\isacharparenright}{\kern0pt}{\isacharsemicolon}{\kern0pt}\ \isaconst{prf{\isacharunderscore}{\kern0pt}derives{\isachardot}{\kern0pt}entails}\ {\isacharparenleft}{\kern0pt}\isaconst{sri{\isacharunderscore}{\kern0pt}host{\isachardot}{\kern0pt}sri{\isacharunderscore}{\kern0pt}derives}\ \isavar{E}\ \isavar{ar}\ \isavar{ante}\ \isavar{X}\ {\isacharparenleft}{\kern0pt}{\isasymlambda}{\isacharunderscore}{\kern0pt}\ {\isacharunderscore}{\kern0pt}{\isachardot}{\kern0pt}\ {\isacharbrackleft}{\kern0pt}{\isacharbrackright}{\kern0pt}{\isacharparenright}{\kern0pt}{\isacharparenright}{\kern0pt}\ \isavar{{\isasymGamma}}\ {\isacharparenleft}{\kern0pt}\isaconst{fkiGz}\ \isactrlbold {\isasymcdot}\ \isavar{z}{\isacharparenright}{\kern0pt}{\isacharsemicolon}{\kern0pt}\ \isaconst{prf{\isacharunderscore}{\kern0pt}derives{\isachardot}{\kern0pt}entails}\ {\isacharparenleft}{\kern0pt}\isaconst{sri{\isacharunderscore}{\kern0pt}host{\isachardot}{\kern0pt}sri{\isacharunderscore}{\kern0pt}derives}\ \isavar{E}\ \isavar{ar}\ \isavar{ante}\ \isavar{X}\ {\isacharparenleft}{\kern0pt}{\isasymlambda}{\isacharunderscore}{\kern0pt}\ {\isacharunderscore}{\kern0pt}{\isachardot}{\kern0pt}\ {\isacharbrackleft}{\kern0pt}{\isacharbrackright}{\kern0pt}{\isacharparenright}{\kern0pt}{\isacharparenright}{\kern0pt}\ \isavar{{\isasymGamma}}\ {\isacharparenleft}{\kern0pt}\isaconst{tV}\ \isaconst{trmTr}\ {\isacharparenleft}{\kern0pt}\isaconst{iSubM}\ {\isacharparenleft}{\kern0pt}\isaconst{updSubM}\ \isavar{z}\ \isavar{ka}\ \isavar{a}{\isacharparenright}{\kern0pt}\ {\isacharparenleft}{\kern0pt}\isaconst{cpPair}\ \isactrlbold {\isadigit{0}}\ \isavar{ka}{\isacharparenright}{\kern0pt}{\isacharparenright}{\kern0pt}\ \isavar{va}{\isacharparenright}{\kern0pt}{\isacharsemicolon}{\kern0pt}\ \isaconst{prf{\isacharunderscore}{\kern0pt}derives{\isachardot}{\kern0pt}entails}\ {\isacharparenleft}{\kern0pt}\isaconst{sri{\isacharunderscore}{\kern0pt}host{\isachardot}{\kern0pt}sri{\isacharunderscore}{\kern0pt}derives}\ \isavar{E}\ \isavar{ar}\ \isavar{ante}\ \isavar{X}\ {\isacharparenleft}{\kern0pt}{\isasymlambda}{\isacharunderscore}{\kern0pt}\ {\isacharunderscore}{\kern0pt}{\isachardot}{\kern0pt}\ {\isacharbrackleft}{\kern0pt}{\isacharbrackright}{\kern0pt}{\isacharparenright}{\kern0pt}{\isacharparenright}{\kern0pt}\ \isavar{{\isasymGamma}}\ {\isacharparenleft}{\kern0pt}\isaconst{tV}\ \isaconst{trmTr}\ {\isacharparenleft}{\kern0pt}\isaconst{iSubM}\ {\isacharparenleft}{\kern0pt}\isaconst{updSubM}\ \isavar{z}\ \isavar{ka}\ \isavar{b}{\isacharparenright}{\kern0pt}\ {\isacharparenleft}{\kern0pt}\isaconst{cpPair}\ \isactrlbold {\isadigit{0}}\ \isavar{ka}{\isacharparenright}{\kern0pt}{\isacharparenright}{\kern0pt}\ \isavar{va}{\isacharparenright}{\kern0pt}{\isacharsemicolon}{\kern0pt}\ \isaconst{prf{\isacharunderscore}{\kern0pt}derives{\isachardot}{\kern0pt}entails}\ {\isacharparenleft}{\kern0pt}\isaconst{sri{\isacharunderscore}{\kern0pt}host{\isachardot}{\kern0pt}sri{\isacharunderscore}{\kern0pt}derives}\ \isavar{E}\ \isavar{ar}\ \isavar{ante}\ \isavar{X}\ {\isacharparenleft}{\kern0pt}{\isasymlambda}{\isacharunderscore}{\kern0pt}\ {\isacharunderscore}{\kern0pt}{\isachardot}{\kern0pt}\ {\isacharbrackleft}{\kern0pt}{\isacharbrackright}{\kern0pt}{\isacharparenright}{\kern0pt}{\isacharparenright}{\kern0pt}\ \isavar{{\isasymGamma}}\ {\isacharparenleft}{\kern0pt}\isaconst{tV}\ \isaconst{trmTr}\ {\isacharparenleft}{\kern0pt}\isaconst{iSubM}\ {\isacharparenleft}{\kern0pt}\isaconst{updSubM}\ \isavar{z}\ \isavar{ka}\ \isavar{a}{\isacharparenright}{\kern0pt}\ \isavar{c}{\isacharparenright}{\kern0pt}\ \isavar{r}{\isacharparenright}{\kern0pt}{\isacharsemicolon}{\kern0pt}\ \isaconst{wft}\ \isavar{z}{\isacharsemicolon}{\kern0pt}\ \isaconst{wft}\ \isavar{ka}{\isacharsemicolon}{\kern0pt}\ \isaconst{wft}\ \isavar{c}{\isacharsemicolon}{\kern0pt}\ \isaconst{wft}\ \isavar{a}{\isacharsemicolon}{\kern0pt}\ \isaconst{wft}\ \isavar{b}{\isacharsemicolon}{\kern0pt}\ \isaconst{wft}\ \isavar{va}{\isacharsemicolon}{\kern0pt}\ \isaconst{wft}\ \isavar{r}{\isasymrbrakk}\ {\isasymLongrightarrow}\ \isaconst{prf{\isacharunderscore}{\kern0pt}derives{\isachardot}{\kern0pt}entails}\ {\isacharparenleft}{\kern0pt}\isaconst{sri{\isacharunderscore}{\kern0pt}host{\isachardot}{\kern0pt}sri{\isacharunderscore}{\kern0pt}derives}\ \isavar{E}\ \isavar{ar}\ \isavar{ante}\ \isavar{X}\ {\isacharparenleft}{\kern0pt}{\isasymlambda}{\isacharunderscore}{\kern0pt}\ {\isacharunderscore}{\kern0pt}{\isachardot}{\kern0pt}\ {\isacharbrackleft}{\kern0pt}{\isacharbrackright}{\kern0pt}{\isacharparenright}{\kern0pt}{\isacharparenright}{\kern0pt}\ \isavar{{\isasymGamma}}\ {\isacharparenleft}{\kern0pt}\isaconst{tV}\ \isaconst{trmTr}\ {\isacharparenleft}{\kern0pt}\isaconst{iSubM}\ {\isacharparenleft}{\kern0pt}\isaconst{updSubM}\ \isavar{z}\ \isavar{ka}\ \isavar{b}{\isacharparenright}{\kern0pt}\ \isavar{c}{\isacharparenright}{\kern0pt}\ \isavar{r}{\isacharparenright}{\kern0pt}}%
}%
\SNIP{SIGA-Paper-Statements:thm:c3-app-swap+1-0}{%
\isakeywordONE{thm}\isamarkupfalse%
\ c{\isadigit{3}}{\isacharunderscore}{\kern0pt}app{\isacharunderscore}{\kern0pt}swap%
\isanewline%
}%
\SNIP{SIGA-Paper-Statements:thm:c3-app-swap+1-1}{%
\isa{{\isasymlbrakk}\isaconst{c{\isadigit{3}}{\isacharunderscore}{\kern0pt}exG}\ \isavar{slt}\ \isavar{sR}\ \isavar{E}\ \isavar{ar}\ \isavar{lv}\ \isavar{ante}\ \isavar{X}\ \isavar{kU}\ \isavar{kH}{\isacharsemicolon}{\kern0pt}\ \isaconst{prf{\isacharunderscore}{\kern0pt}derives{\isachardot}{\kern0pt}entails}\ {\isacharparenleft}{\kern0pt}\isaconst{sri{\isacharunderscore}{\kern0pt}host{\isachardot}{\kern0pt}sri{\isacharunderscore}{\kern0pt}derives}\ \isavar{E}\ \isavar{ar}\ \isavar{ante}\ \isavar{X}\ {\isacharparenleft}{\kern0pt}{\isasymlambda}{\isacharunderscore}{\kern0pt}\ {\isacharunderscore}{\kern0pt}{\isachardot}{\kern0pt}\ {\isacharbrackleft}{\kern0pt}{\isacharbrackright}{\kern0pt}{\isacharparenright}{\kern0pt}{\isacharparenright}{\kern0pt}\ \isavar{{\isasymTheta}}\ {\isacharparenleft}{\kern0pt}\isavar{z}\ \isactrlbold N{\isacharparenright}{\kern0pt}{\isacharsemicolon}{\kern0pt}\ \isaconst{prf{\isacharunderscore}{\kern0pt}derives{\isachardot}{\kern0pt}entails}\ {\isacharparenleft}{\kern0pt}\isaconst{sri{\isacharunderscore}{\kern0pt}host{\isachardot}{\kern0pt}sri{\isacharunderscore}{\kern0pt}derives}\ \isavar{E}\ \isavar{ar}\ \isavar{ante}\ \isavar{X}\ {\isacharparenleft}{\kern0pt}{\isasymlambda}{\isacharunderscore}{\kern0pt}\ {\isacharunderscore}{\kern0pt}{\isachardot}{\kern0pt}\ {\isacharbrackleft}{\kern0pt}{\isacharbrackright}{\kern0pt}{\isacharparenright}{\kern0pt}{\isacharparenright}{\kern0pt}\ \isavar{{\isasymTheta}}\ {\isacharparenleft}{\kern0pt}\isaconst{fkiGz}\ \isactrlbold {\isasymcdot}\ \isavar{z}{\isacharparenright}{\kern0pt}{\isacharsemicolon}{\kern0pt}\ \isaconst{prf{\isacharunderscore}{\kern0pt}derives{\isachardot}{\kern0pt}entails}\ {\isacharparenleft}{\kern0pt}\isaconst{sri{\isacharunderscore}{\kern0pt}host{\isachardot}{\kern0pt}sri{\isacharunderscore}{\kern0pt}derives}\ \isavar{E}\ \isavar{ar}\ \isavar{ante}\ \isavar{X}\ {\isacharparenleft}{\kern0pt}{\isasymlambda}{\isacharunderscore}{\kern0pt}\ {\isacharunderscore}{\kern0pt}{\isachardot}{\kern0pt}\ {\isacharbrackleft}{\kern0pt}{\isacharbrackright}{\kern0pt}{\isacharparenright}{\kern0pt}{\isacharparenright}{\kern0pt}\ \isavar{{\isasymTheta}}\ {\isacharparenleft}{\kern0pt}\isavar{f}\ \isactrlbold N{\isacharparenright}{\kern0pt}{\isacharsemicolon}{\kern0pt}\ \isaconst{prf{\isacharunderscore}{\kern0pt}derives{\isachardot}{\kern0pt}entails}\ {\isacharparenleft}{\kern0pt}\isaconst{sri{\isacharunderscore}{\kern0pt}host{\isachardot}{\kern0pt}sri{\isacharunderscore}{\kern0pt}derives}\ \isavar{E}\ \isavar{ar}\ \isavar{ante}\ \isavar{X}\ {\isacharparenleft}{\kern0pt}{\isasymlambda}{\isacharunderscore}{\kern0pt}\ {\isacharunderscore}{\kern0pt}{\isachardot}{\kern0pt}\ {\isacharbrackleft}{\kern0pt}{\isacharbrackright}{\kern0pt}{\isacharparenright}{\kern0pt}{\isacharparenright}{\kern0pt}\ \isavar{{\isasymTheta}}\ {\isacharparenleft}{\kern0pt}\isaconst{iWft}\ \isavar{f}\ \isactrlbold {\isasymnoteq}\ \isactrlbold {\isadigit{0}}{\isacharparenright}{\kern0pt}{\isacharsemicolon}{\kern0pt}\ \isaconst{prf{\isacharunderscore}{\kern0pt}derives{\isachardot}{\kern0pt}entails}\ {\isacharparenleft}{\kern0pt}\isaconst{sri{\isacharunderscore}{\kern0pt}host{\isachardot}{\kern0pt}sri{\isacharunderscore}{\kern0pt}derives}\ \isavar{E}\ \isavar{ar}\ \isavar{ante}\ \isavar{X}\ {\isacharparenleft}{\kern0pt}{\isasymlambda}{\isacharunderscore}{\kern0pt}\ {\isacharunderscore}{\kern0pt}{\isachardot}{\kern0pt}\ {\isacharbrackleft}{\kern0pt}{\isacharbrackright}{\kern0pt}{\isacharparenright}{\kern0pt}{\isacharparenright}{\kern0pt}\ \isavar{{\isasymTheta}}\ {\isacharparenleft}{\kern0pt}\isavar{a}\ \isactrlbold N{\isacharparenright}{\kern0pt}{\isacharsemicolon}{\kern0pt}\ \isaconst{prf{\isacharunderscore}{\kern0pt}derives{\isachardot}{\kern0pt}entails}\ {\isacharparenleft}{\kern0pt}\isaconst{sri{\isacharunderscore}{\kern0pt}host{\isachardot}{\kern0pt}sri{\isacharunderscore}{\kern0pt}derives}\ \isavar{E}\ \isavar{ar}\ \isavar{ante}\ \isavar{X}\ {\isacharparenleft}{\kern0pt}{\isasymlambda}{\isacharunderscore}{\kern0pt}\ {\isacharunderscore}{\kern0pt}{\isachardot}{\kern0pt}\ {\isacharbrackleft}{\kern0pt}{\isacharbrackright}{\kern0pt}{\isacharparenright}{\kern0pt}{\isacharparenright}{\kern0pt}\ \isavar{{\isasymTheta}}\ {\isacharparenleft}{\kern0pt}\isaconst{iWft}\ \isavar{a}\ \isactrlbold {\isasymnoteq}\ \isactrlbold {\isadigit{0}}{\isacharparenright}{\kern0pt}{\isacharsemicolon}{\kern0pt}\ \isaconst{prf{\isacharunderscore}{\kern0pt}derives{\isachardot}{\kern0pt}entails}\ {\isacharparenleft}{\kern0pt}\isaconst{sri{\isacharunderscore}{\kern0pt}host{\isachardot}{\kern0pt}sri{\isacharunderscore}{\kern0pt}derives}\ \isavar{E}\ \isavar{ar}\ \isavar{ante}\ \isavar{X}\ {\isacharparenleft}{\kern0pt}{\isasymlambda}{\isacharunderscore}{\kern0pt}\ {\isacharunderscore}{\kern0pt}{\isachardot}{\kern0pt}\ {\isacharbrackleft}{\kern0pt}{\isacharbrackright}{\kern0pt}{\isacharparenright}{\kern0pt}{\isacharparenright}{\kern0pt}\ \isavar{{\isasymTheta}}\ {\isacharparenleft}{\kern0pt}\isaconst{iIsCode}\ \isavar{a}\ \isactrlbold {\isasymnoteq}\ \isactrlbold {\isadigit{0}}{\isacharparenright}{\kern0pt}{\isacharsemicolon}{\kern0pt}\ \isaconst{prf{\isacharunderscore}{\kern0pt}derives{\isachardot}{\kern0pt}entails}\ {\isacharparenleft}{\kern0pt}\isaconst{sri{\isacharunderscore}{\kern0pt}host{\isachardot}{\kern0pt}sri{\isacharunderscore}{\kern0pt}derives}\ \isavar{E}\ \isavar{ar}\ \isavar{ante}\ \isavar{X}\ {\isacharparenleft}{\kern0pt}{\isasymlambda}{\isacharunderscore}{\kern0pt}\ {\isacharunderscore}{\kern0pt}{\isachardot}{\kern0pt}\ {\isacharbrackleft}{\kern0pt}{\isacharbrackright}{\kern0pt}{\isacharparenright}{\kern0pt}{\isacharparenright}{\kern0pt}\ \isavar{{\isasymTheta}}\ {\isacharparenleft}{\kern0pt}\isavar{b}\ \isactrlbold N{\isacharparenright}{\kern0pt}{\isacharsemicolon}{\kern0pt}\ \isaconst{prf{\isacharunderscore}{\kern0pt}derives{\isachardot}{\kern0pt}entails}\ {\isacharparenleft}{\kern0pt}\isaconst{sri{\isacharunderscore}{\kern0pt}host{\isachardot}{\kern0pt}sri{\isacharunderscore}{\kern0pt}derives}\ \isavar{E}\ \isavar{ar}\ \isavar{ante}\ \isavar{X}\ {\isacharparenleft}{\kern0pt}{\isasymlambda}{\isacharunderscore}{\kern0pt}\ {\isacharunderscore}{\kern0pt}{\isachardot}{\kern0pt}\ {\isacharbrackleft}{\kern0pt}{\isacharbrackright}{\kern0pt}{\isacharparenright}{\kern0pt}{\isacharparenright}{\kern0pt}\ \isavar{{\isasymTheta}}\ {\isacharparenleft}{\kern0pt}\isaconst{iWft}\ \isavar{b}\ \isactrlbold {\isasymnoteq}\ \isactrlbold {\isadigit{0}}{\isacharparenright}{\kern0pt}{\isacharsemicolon}{\kern0pt}\ \isaconst{prf{\isacharunderscore}{\kern0pt}derives{\isachardot}{\kern0pt}entails}\ {\isacharparenleft}{\kern0pt}\isaconst{sri{\isacharunderscore}{\kern0pt}host{\isachardot}{\kern0pt}sri{\isacharunderscore}{\kern0pt}derives}\ \isavar{E}\ \isavar{ar}\ \isavar{ante}\ \isavar{X}\ {\isacharparenleft}{\kern0pt}{\isasymlambda}{\isacharunderscore}{\kern0pt}\ {\isacharunderscore}{\kern0pt}{\isachardot}{\kern0pt}\ {\isacharbrackleft}{\kern0pt}{\isacharbrackright}{\kern0pt}{\isacharparenright}{\kern0pt}{\isacharparenright}{\kern0pt}\ \isavar{{\isasymTheta}}\ {\isacharparenleft}{\kern0pt}\isaconst{iIsCode}\ \isavar{b}\ \isactrlbold {\isasymnoteq}\ \isactrlbold {\isadigit{0}}{\isacharparenright}{\kern0pt}{\isacharsemicolon}{\kern0pt}\ \isaconst{prf{\isacharunderscore}{\kern0pt}derives{\isachardot}{\kern0pt}entails}\ {\isacharparenleft}{\kern0pt}\isaconst{sri{\isacharunderscore}{\kern0pt}host{\isachardot}{\kern0pt}sri{\isacharunderscore}{\kern0pt}derives}\ \isavar{E}\ \isavar{ar}\ \isavar{ante}\ \isavar{X}\ {\isacharparenleft}{\kern0pt}{\isasymlambda}{\isacharunderscore}{\kern0pt}\ {\isacharunderscore}{\kern0pt}{\isachardot}{\kern0pt}\ {\isacharbrackleft}{\kern0pt}{\isacharbrackright}{\kern0pt}{\isacharparenright}{\kern0pt}{\isacharparenright}{\kern0pt}\ \isavar{{\isasymTheta}}\ {\isacharparenleft}{\kern0pt}\isavar{n}\ \isactrlbold N{\isacharparenright}{\kern0pt}{\isacharsemicolon}{\kern0pt}\ \isaconst{prf{\isacharunderscore}{\kern0pt}derives{\isachardot}{\kern0pt}entails}\ {\isacharparenleft}{\kern0pt}\isaconst{sri{\isacharunderscore}{\kern0pt}host{\isachardot}{\kern0pt}sri{\isacharunderscore}{\kern0pt}derives}\ \isavar{E}\ \isavar{ar}\ \isavar{ante}\ \isavar{X}\ {\isacharparenleft}{\kern0pt}{\isasymlambda}{\isacharunderscore}{\kern0pt}\ {\isacharunderscore}{\kern0pt}{\isachardot}{\kern0pt}\ {\isacharbrackleft}{\kern0pt}{\isacharbrackright}{\kern0pt}{\isacharparenright}{\kern0pt}{\isacharparenright}{\kern0pt}\ \isavar{{\isasymTheta}}\ {\isacharparenleft}{\kern0pt}\isaconst{tV}\ \isaconst{trmTr}\ \isavar{a}\ \isavar{n}{\isacharparenright}{\kern0pt}{\isacharsemicolon}{\kern0pt}\ \isaconst{prf{\isacharunderscore}{\kern0pt}derives{\isachardot}{\kern0pt}entails}\ {\isacharparenleft}{\kern0pt}\isaconst{sri{\isacharunderscore}{\kern0pt}host{\isachardot}{\kern0pt}sri{\isacharunderscore}{\kern0pt}derives}\ \isavar{E}\ \isavar{ar}\ \isavar{ante}\ \isavar{X}\ {\isacharparenleft}{\kern0pt}{\isasymlambda}{\isacharunderscore}{\kern0pt}\ {\isacharunderscore}{\kern0pt}{\isachardot}{\kern0pt}\ {\isacharbrackleft}{\kern0pt}{\isacharbrackright}{\kern0pt}{\isacharparenright}{\kern0pt}{\isacharparenright}{\kern0pt}\ \isavar{{\isasymTheta}}\ {\isacharparenleft}{\kern0pt}\isaconst{tV}\ \isaconst{trmTr}\ \isavar{b}\ \isavar{n}{\isacharparenright}{\kern0pt}{\isacharsemicolon}{\kern0pt}\ \isaconst{prf{\isacharunderscore}{\kern0pt}derives{\isachardot}{\kern0pt}entails}\ {\isacharparenleft}{\kern0pt}\isaconst{sri{\isacharunderscore}{\kern0pt}host{\isachardot}{\kern0pt}sri{\isacharunderscore}{\kern0pt}derives}\ \isavar{E}\ \isavar{ar}\ \isavar{ante}\ \isavar{X}\ {\isacharparenleft}{\kern0pt}{\isasymlambda}{\isacharunderscore}{\kern0pt}\ {\isacharunderscore}{\kern0pt}{\isachardot}{\kern0pt}\ {\isacharbrackleft}{\kern0pt}{\isacharbrackright}{\kern0pt}{\isacharparenright}{\kern0pt}{\isacharparenright}{\kern0pt}\ \isavar{{\isasymTheta}}\ {\isacharparenleft}{\kern0pt}\isavar{r}\ \isactrlbold N{\isacharparenright}{\kern0pt}{\isacharsemicolon}{\kern0pt}\ \isaconst{prf{\isacharunderscore}{\kern0pt}derives{\isachardot}{\kern0pt}entails}\ {\isacharparenleft}{\kern0pt}\isaconst{sri{\isacharunderscore}{\kern0pt}host{\isachardot}{\kern0pt}sri{\isacharunderscore}{\kern0pt}derives}\ \isavar{E}\ \isavar{ar}\ \isavar{ante}\ \isavar{X}\ {\isacharparenleft}{\kern0pt}{\isasymlambda}{\isacharunderscore}{\kern0pt}\ {\isacharunderscore}{\kern0pt}{\isachardot}{\kern0pt}\ {\isacharbrackleft}{\kern0pt}{\isacharbrackright}{\kern0pt}{\isacharparenright}{\kern0pt}{\isacharparenright}{\kern0pt}\ \isavar{{\isasymTheta}}\ {\isacharparenleft}{\kern0pt}\isaconst{tV}\ \isaconst{trmTr}\ {\isacharparenleft}{\kern0pt}\isaconst{mkAppS}\ {\isacharparenleft}{\kern0pt}\isaconst{iSubM}\ \isavar{z}\ \isavar{f}{\isacharparenright}{\kern0pt}\ \isavar{a}{\isacharparenright}{\kern0pt}\ \isavar{r}{\isacharparenright}{\kern0pt}{\isacharsemicolon}{\kern0pt}\ \isaconst{wft}\ \isavar{z}{\isacharsemicolon}{\kern0pt}\ \isaconst{wft}\ \isavar{f}{\isacharsemicolon}{\kern0pt}\ \isaconst{wft}\ \isavar{a}{\isacharsemicolon}{\kern0pt}\ \isaconst{wft}\ \isavar{b}{\isacharsemicolon}{\kern0pt}\ \isaconst{wft}\ \isavar{n}{\isacharsemicolon}{\kern0pt}\ \isaconst{wft}\ \isavar{r}{\isasymrbrakk}\ {\isasymLongrightarrow}\ \isaconst{prf{\isacharunderscore}{\kern0pt}derives{\isachardot}{\kern0pt}entails}\ {\isacharparenleft}{\kern0pt}\isaconst{sri{\isacharunderscore}{\kern0pt}host{\isachardot}{\kern0pt}sri{\isacharunderscore}{\kern0pt}derives}\ \isavar{E}\ \isavar{ar}\ \isavar{ante}\ \isavar{X}\ {\isacharparenleft}{\kern0pt}{\isasymlambda}{\isacharunderscore}{\kern0pt}\ {\isacharunderscore}{\kern0pt}{\isachardot}{\kern0pt}\ {\isacharbrackleft}{\kern0pt}{\isacharbrackright}{\kern0pt}{\isacharparenright}{\kern0pt}{\isacharparenright}{\kern0pt}\ \isavar{{\isasymTheta}}\ {\isacharparenleft}{\kern0pt}\isaconst{tV}\ \isaconst{trmTr}\ {\isacharparenleft}{\kern0pt}\isaconst{mkAppS}\ {\isacharparenleft}{\kern0pt}\isaconst{iSubM}\ \isavar{z}\ \isavar{f}{\isacharparenright}{\kern0pt}\ \isavar{b}{\isacharparenright}{\kern0pt}\ \isavar{r}{\isacharparenright}{\kern0pt}}%
}%
\SNIP{SIGA-Paper-Statements:thm:c3-nd-pad+1-0}{%
\isakeywordONE{thm}\isamarkupfalse%
\ c{\isadigit{3}}{\isacharunderscore}{\kern0pt}nd{\isacharunderscore}{\kern0pt}pad%
\isanewline%
}%
\SNIP{SIGA-Paper-Statements:thm:c3-nd-pad+1-1}{%
\isa{{\isasymlbrakk}\isaconst{c{\isadigit{3}}{\isacharunderscore}{\kern0pt}exG}\ \isavar{slt}\ \isavar{sR}\ \isavar{E}\ \isavar{ar}\ \isavar{lv}\ \isavar{ante}\ \isavar{X}\ \isavar{kU}\ \isavar{kH}{\isacharsemicolon}{\kern0pt}\ \isaconst{wfcW}\ {\isacharparenleft}{\kern0pt}\isaconst{wftx}\ \isavar{E}{\isacharparenright}{\kern0pt}\ \isavar{{\isasymGamma}}{\isacharsemicolon}{\kern0pt}\ \isaconst{prf{\isacharunderscore}{\kern0pt}derives{\isachardot}{\kern0pt}entails}\ {\isacharparenleft}{\kern0pt}\isaconst{sri{\isacharunderscore}{\kern0pt}host{\isachardot}{\kern0pt}sri{\isacharunderscore}{\kern0pt}derives}\ \isavar{E}\ \isavar{ar}\ \isavar{ante}\ \isavar{X}\ {\isacharparenleft}{\kern0pt}{\isasymlambda}{\isacharunderscore}{\kern0pt}\ {\isacharunderscore}{\kern0pt}{\isachardot}{\kern0pt}\ {\isacharbrackleft}{\kern0pt}{\isacharbrackright}{\kern0pt}{\isacharparenright}{\kern0pt}{\isacharparenright}{\kern0pt}\ \isavar{{\isasymGamma}}\ {\isacharparenleft}{\kern0pt}\isavar{j}\ \isactrlbold N{\isacharparenright}{\kern0pt}{\isacharsemicolon}{\kern0pt}\ \isaconst{prf{\isacharunderscore}{\kern0pt}derives{\isachardot}{\kern0pt}entails}\ {\isacharparenleft}{\kern0pt}\isaconst{sri{\isacharunderscore}{\kern0pt}host{\isachardot}{\kern0pt}sri{\isacharunderscore}{\kern0pt}derives}\ \isavar{E}\ \isavar{ar}\ \isavar{ante}\ \isavar{X}\ {\isacharparenleft}{\kern0pt}{\isasymlambda}{\isacharunderscore}{\kern0pt}\ {\isacharunderscore}{\kern0pt}{\isachardot}{\kern0pt}\ {\isacharbrackleft}{\kern0pt}{\isacharbrackright}{\kern0pt}{\isacharparenright}{\kern0pt}{\isacharparenright}{\kern0pt}\ \isavar{{\isasymGamma}}\ {\isacharparenleft}{\kern0pt}\isavar{K}\ \isactrlbold N{\isacharparenright}{\kern0pt}{\isacharsemicolon}{\kern0pt}\ \isaconst{prf{\isacharunderscore}{\kern0pt}derives{\isachardot}{\kern0pt}entails}\ {\isacharparenleft}{\kern0pt}\isaconst{sri{\isacharunderscore}{\kern0pt}host{\isachardot}{\kern0pt}sri{\isacharunderscore}{\kern0pt}derives}\ \isavar{E}\ \isavar{ar}\ \isavar{ante}\ \isavar{X}\ {\isacharparenleft}{\kern0pt}{\isasymlambda}{\isacharunderscore}{\kern0pt}\ {\isacharunderscore}{\kern0pt}{\isachardot}{\kern0pt}\ {\isacharbrackleft}{\kern0pt}{\isacharbrackright}{\kern0pt}{\isacharparenright}{\kern0pt}{\isacharparenright}{\kern0pt}\ \isavar{{\isasymGamma}}\ {\isacharparenleft}{\kern0pt}\isaconst{gapSub}\ {\isacharparenleft}{\kern0pt}\isactrlbold S\ \isavar{j}{\isacharparenright}{\kern0pt}\ \isavar{K}\ \isactrlbold {\isacharequal}{\kern0pt}\ \isactrlbold {\isadigit{0}}{\isacharparenright}{\kern0pt}{\isacharsemicolon}{\kern0pt}\ \isaconst{prf{\isacharunderscore}{\kern0pt}derives{\isachardot}{\kern0pt}entails}\ {\isacharparenleft}{\kern0pt}\isaconst{sri{\isacharunderscore}{\kern0pt}host{\isachardot}{\kern0pt}sri{\isacharunderscore}{\kern0pt}derives}\ \isavar{E}\ \isavar{ar}\ \isavar{ante}\ \isavar{X}\ {\isacharparenleft}{\kern0pt}{\isasymlambda}{\isacharunderscore}{\kern0pt}\ {\isacharunderscore}{\kern0pt}{\isachardot}{\kern0pt}\ {\isacharbrackleft}{\kern0pt}{\isacharbrackright}{\kern0pt}{\isacharparenright}{\kern0pt}{\isacharparenright}{\kern0pt}\ \isavar{{\isasymGamma}}\ {\isacharparenleft}{\kern0pt}\isaconst{c{\isadigit{3}}{\isacharunderscore}{\kern0pt}exG{\isachardot}{\kern0pt}c{\isadigit{3}}NdG}\ \isavar{kH}\ \isavar{j}\ \isavar{K}{\isacharparenright}{\kern0pt}{\isacharsemicolon}{\kern0pt}\ \isaconst{wft}\ \isavar{j}{\isacharsemicolon}{\kern0pt}\ \isaconst{wft}\ \isavar{K}{\isasymrbrakk}\ {\isasymLongrightarrow}\ \isaconst{prf{\isacharunderscore}{\kern0pt}derives{\isachardot}{\kern0pt}entails}\ {\isacharparenleft}{\kern0pt}\isaconst{sri{\isacharunderscore}{\kern0pt}host{\isachardot}{\kern0pt}sri{\isacharunderscore}{\kern0pt}derives}\ \isavar{E}\ \isavar{ar}\ \isavar{ante}\ \isavar{X}\ {\isacharparenleft}{\kern0pt}{\isasymlambda}{\isacharunderscore}{\kern0pt}\ {\isacharunderscore}{\kern0pt}{\isachardot}{\kern0pt}\ {\isacharbrackleft}{\kern0pt}{\isacharbrackright}{\kern0pt}{\isacharparenright}{\kern0pt}{\isacharparenright}{\kern0pt}\ \isavar{{\isasymGamma}}\ {\isacharparenleft}{\kern0pt}\isaconst{c{\isadigit{3}}{\isacharunderscore}{\kern0pt}exG{\isachardot}{\kern0pt}c{\isadigit{3}}NdG}\ \isavar{kH}\ \isavar{j}\ {\isacharparenleft}{\kern0pt}\isactrlbold S\ \isavar{j}{\isacharparenright}{\kern0pt}{\isacharparenright}{\kern0pt}}%
}%
\SNIP{SIGA-Paper-Statements:thm:c3-ct-I+1-0}{%
\isakeywordONE{thm}\isamarkupfalse%
\ c{\isadigit{3}}{\isacharunderscore}{\kern0pt}ct{\isacharunderscore}{\kern0pt}I%
\isanewline%
}%
\SNIP{SIGA-Paper-Statements:thm:c3-ct-I+1-1}{%
\isa{{\isasymlbrakk}\isaconst{c{\isadigit{3}}{\isacharunderscore}{\kern0pt}exG}\ \isavar{slt}\ \isavar{sR}\ \isavar{E}\ \isavar{ar}\ \isavar{lv}\ \isavar{ante}\ \isavar{X}\ \isavar{kU}\ \isavar{kH}{\isacharsemicolon}{\kern0pt}\ \isaconst{wfcW}\ {\isacharparenleft}{\kern0pt}\isaconst{wftx}\ \isavar{E}{\isacharparenright}{\kern0pt}\ \isavar{{\isasymGamma}}{\isacharsemicolon}{\kern0pt}\ \isaconst{prf{\isacharunderscore}{\kern0pt}derives{\isachardot}{\kern0pt}entails}\ {\isacharparenleft}{\kern0pt}\isaconst{sri{\isacharunderscore}{\kern0pt}host{\isachardot}{\kern0pt}sri{\isacharunderscore}{\kern0pt}derives}\ \isavar{E}\ \isavar{ar}\ \isavar{ante}\ \isavar{X}\ {\isacharparenleft}{\kern0pt}{\isasymlambda}{\isacharunderscore}{\kern0pt}\ {\isacharunderscore}{\kern0pt}{\isachardot}{\kern0pt}\ {\isacharbrackleft}{\kern0pt}{\isacharbrackright}{\kern0pt}{\isacharparenright}{\kern0pt}{\isacharparenright}{\kern0pt}\ \isavar{{\isasymGamma}}\ {\isacharparenleft}{\kern0pt}\isaconst{c{\isadigit{3}}{\isacharunderscore}{\kern0pt}exG{\isachardot}{\kern0pt}c{\isadigit{3}}AllT}\ \isavar{kH}\ {\isacharparenleft}{\kern0pt}\isaconst{cpSnd}\ \isavar{k}{\isacharparenright}{\kern0pt}{\isacharparenright}{\kern0pt}{\isacharsemicolon}{\kern0pt}\ \isaconst{prf{\isacharunderscore}{\kern0pt}derives{\isachardot}{\kern0pt}entails}\ {\isacharparenleft}{\kern0pt}\isaconst{sri{\isacharunderscore}{\kern0pt}host{\isachardot}{\kern0pt}sri{\isacharunderscore}{\kern0pt}derives}\ \isavar{E}\ \isavar{ar}\ \isavar{ante}\ \isavar{X}\ {\isacharparenleft}{\kern0pt}{\isasymlambda}{\isacharunderscore}{\kern0pt}\ {\isacharunderscore}{\kern0pt}{\isachardot}{\kern0pt}\ {\isacharbrackleft}{\kern0pt}{\isacharbrackright}{\kern0pt}{\isacharparenright}{\kern0pt}{\isacharparenright}{\kern0pt}\ \isavar{{\isasymGamma}}\ {\isacharparenleft}{\kern0pt}\isavar{k}\ \isactrlbold N{\isacharparenright}{\kern0pt}{\isacharsemicolon}{\kern0pt}\ \isaconst{prf{\isacharunderscore}{\kern0pt}derives{\isachardot}{\kern0pt}entails}\ {\isacharparenleft}{\kern0pt}\isaconst{sri{\isacharunderscore}{\kern0pt}host{\isachardot}{\kern0pt}sri{\isacharunderscore}{\kern0pt}derives}\ \isavar{E}\ \isavar{ar}\ \isavar{ante}\ \isavar{X}\ {\isacharparenleft}{\kern0pt}{\isasymlambda}{\isacharunderscore}{\kern0pt}\ {\isacharunderscore}{\kern0pt}{\isachardot}{\kern0pt}\ {\isacharbrackleft}{\kern0pt}{\isacharbrackright}{\kern0pt}{\isacharparenright}{\kern0pt}{\isacharparenright}{\kern0pt}\ \isavar{{\isasymGamma}}\ {\isacharparenleft}{\kern0pt}\isavar{z}\ \isactrlbold N{\isacharparenright}{\kern0pt}{\isacharsemicolon}{\kern0pt}\ \isaconst{prf{\isacharunderscore}{\kern0pt}derives{\isachardot}{\kern0pt}entails}\ {\isacharparenleft}{\kern0pt}\isaconst{sri{\isacharunderscore}{\kern0pt}host{\isachardot}{\kern0pt}sri{\isacharunderscore}{\kern0pt}derives}\ \isavar{E}\ \isavar{ar}\ \isavar{ante}\ \isavar{X}\ {\isacharparenleft}{\kern0pt}{\isasymlambda}{\isacharunderscore}{\kern0pt}\ {\isacharunderscore}{\kern0pt}{\isachardot}{\kern0pt}\ {\isacharbrackleft}{\kern0pt}{\isacharbrackright}{\kern0pt}{\isacharparenright}{\kern0pt}{\isacharparenright}{\kern0pt}\ \isavar{{\isasymGamma}}\ {\isacharparenleft}{\kern0pt}\isaconst{fkiGz}\ \isactrlbold {\isasymcdot}\ \isavar{z}{\isacharparenright}{\kern0pt}{\isacharsemicolon}{\kern0pt}\ \isaconst{prf{\isacharunderscore}{\kern0pt}derives{\isachardot}{\kern0pt}entails}\ {\isacharparenleft}{\kern0pt}\isaconst{sri{\isacharunderscore}{\kern0pt}host{\isachardot}{\kern0pt}sri{\isacharunderscore}{\kern0pt}derives}\ \isavar{E}\ \isavar{ar}\ \isavar{ante}\ \isavar{X}\ {\isacharparenleft}{\kern0pt}{\isasymlambda}{\isacharunderscore}{\kern0pt}\ {\isacharunderscore}{\kern0pt}{\isachardot}{\kern0pt}\ {\isacharbrackleft}{\kern0pt}{\isacharbrackright}{\kern0pt}{\isacharparenright}{\kern0pt}{\isacharparenright}{\kern0pt}\ \isavar{{\isasymGamma}}\ {\isacharparenleft}{\kern0pt}\isaconst{cmp}\ \isaconst{allClIdx}\ \isactrlbold {\isasymcdot}\ \isavar{z}\ \isactrlbold {\isasymcdot}\ {\isacharparenleft}{\kern0pt}\isactrlbold S\ \isavar{k}{\isacharparenright}{\kern0pt}\ \isactrlbold {\isasymnoteq}\ \isactrlbold {\isadigit{0}}{\isacharparenright}{\kern0pt}{\isacharsemicolon}{\kern0pt}\ \isaconst{prf{\isacharunderscore}{\kern0pt}derives{\isachardot}{\kern0pt}entails}\ {\isacharparenleft}{\kern0pt}\isaconst{sri{\isacharunderscore}{\kern0pt}host{\isachardot}{\kern0pt}sri{\isacharunderscore}{\kern0pt}derives}\ \isavar{E}\ \isavar{ar}\ \isavar{ante}\ \isavar{X}\ {\isacharparenleft}{\kern0pt}{\isasymlambda}{\isacharunderscore}{\kern0pt}\ {\isacharunderscore}{\kern0pt}{\isachardot}{\kern0pt}\ {\isacharbrackleft}{\kern0pt}{\isacharbrackright}{\kern0pt}{\isacharparenright}{\kern0pt}{\isacharparenright}{\kern0pt}\ \isavar{{\isasymGamma}}\ {\isacharparenleft}{\kern0pt}\isaconst{HypT}\ \isaconst{trmTr}\ \isavar{z}\ {\isacharparenleft}{\kern0pt}\isaconst{cpFst}\ {\isacharparenleft}{\kern0pt}\isaconst{cpFst}\ \isavar{k}{\isacharparenright}{\kern0pt}{\isacharparenright}{\kern0pt}{\isacharparenright}{\kern0pt}{\isacharsemicolon}{\kern0pt}\ \isaconst{prf{\isacharunderscore}{\kern0pt}derives{\isachardot}{\kern0pt}entails}\ {\isacharparenleft}{\kern0pt}\isaconst{sri{\isacharunderscore}{\kern0pt}host{\isachardot}{\kern0pt}sri{\isacharunderscore}{\kern0pt}derives}\ \isavar{E}\ \isavar{ar}\ \isavar{ante}\ \isavar{X}\ {\isacharparenleft}{\kern0pt}{\isasymlambda}{\isacharunderscore}{\kern0pt}\ {\isacharunderscore}{\kern0pt}{\isachardot}{\kern0pt}\ {\isacharbrackleft}{\kern0pt}{\isacharbrackright}{\kern0pt}{\isacharparenright}{\kern0pt}{\isacharparenright}{\kern0pt}\ \isavar{{\isasymGamma}}\ {\isacharparenleft}{\kern0pt}\isaconst{cmp}\ {\isacharparenleft}{\kern0pt}\isaconst{validChkD}\ \isavar{Dt}{\isacharparenright}{\kern0pt}\ \isactrlbold {\isasymcdot}\ {\isacharparenleft}{\kern0pt}\isactrlbold S\ \isavar{k}{\isacharparenright}{\kern0pt}\ \isactrlbold {\isasymcdot}\ {\isacharparenleft}{\kern0pt}\isactrlbold S\ \isavar{k}{\isacharparenright}{\kern0pt}\ \isactrlbold {\isacharequal}{\kern0pt}\ \isactrlbold n\isaconst{Suc}\ {\isadigit{0}}{\isacharparenright}{\kern0pt}{\isacharsemicolon}{\kern0pt}\ \isaconst{wft}\ \isavar{z}{\isacharsemicolon}{\kern0pt}\ \isaconst{wft}\ \isavar{k}{\isasymrbrakk}\ {\isasymLongrightarrow}\ \isaconst{prf{\isacharunderscore}{\kern0pt}derives{\isachardot}{\kern0pt}entails}\ {\isacharparenleft}{\kern0pt}\isaconst{sri{\isacharunderscore}{\kern0pt}host{\isachardot}{\kern0pt}sri{\isacharunderscore}{\kern0pt}derives}\ \isavar{E}\ \isavar{ar}\ \isavar{ante}\ \isavar{X}\ {\isacharparenleft}{\kern0pt}{\isasymlambda}{\isacharunderscore}{\kern0pt}\ {\isacharunderscore}{\kern0pt}{\isachardot}{\kern0pt}\ {\isacharbrackleft}{\kern0pt}{\isacharbrackright}{\kern0pt}{\isacharparenright}{\kern0pt}{\isacharparenright}{\kern0pt}\ \isavar{{\isasymGamma}}\ {\isacharparenleft}{\kern0pt}\isaconst{c{\isadigit{3}}CtF}\ \isavar{z}\ \isavar{k}{\isacharparenright}{\kern0pt}}%
}%
\SNIP{SIGA-Paper-Statements:thm:c3-snd-of-R+1-0}{%
\isakeywordONE{thm}\isamarkupfalse%
\ c{\isadigit{3}}{\isacharunderscore}{\kern0pt}snd{\isacharunderscore}{\kern0pt}of{\isacharunderscore}{\kern0pt}R%
\isanewline%
}%
\SNIP{SIGA-Paper-Statements:thm:c3-snd-of-R+1-1}{%
\isa{{\isasymlbrakk}\isaconst{c{\isadigit{3}}{\isacharunderscore}{\kern0pt}exG}\ \isavar{slt}\ \isavar{sR}\ \isavar{E}\ \isavar{ar}\ \isavar{lv}\ \isavar{ante}\ \isavar{X}\ \isavar{kU}\ \isavar{kH}{\isacharsemicolon}{\kern0pt}\ \isaconst{c{\isadigit{3}}SndR}\ \isavar{Dt}\ \isavar{idx}{\isasymrbrakk}\ {\isasymLongrightarrow}\ \isaconst{c{\isadigit{3}}{\isacharunderscore}{\kern0pt}exG{\isachardot}{\kern0pt}c{\isadigit{3}}Snd}\ \isavar{E}\ \isavar{ar}\ \isavar{ante}\ \isavar{X}\ \isavar{kH}\ \isavar{Dt}\ \isavar{idx}}%
}%
\SNIP{SIGA-Paper-Statements:thm:c3-snd-of-RP+1-0}{%
\isakeywordONE{thm}\isamarkupfalse%
\ c{\isadigit{3}}{\isacharunderscore}{\kern0pt}snd{\isacharunderscore}{\kern0pt}of{\isacharunderscore}{\kern0pt}RP%
\isanewline%
}%
\SNIP{SIGA-Paper-Statements:thm:c3-snd-of-RP+1-1}{%
\isa{{\isasymlbrakk}\isaconst{c{\isadigit{3}}{\isacharunderscore}{\kern0pt}exG}\ \isavar{slt}\ \isavar{sR}\ \isavar{E}\ \isavar{ar}\ \isavar{lv}\ \isavar{ante}\ \isavar{X}\ \isavar{kU}\ \isavar{kH}{\isacharsemicolon}{\kern0pt}\ \isaconst{c{\isadigit{3}}SndRP}\ \isavar{Dt}\ \isavar{idx}\ \isavar{P}{\isacharsemicolon}{\kern0pt}\ {\isasymAnd}\isabound{k}\ \isabound{z}{\isachardot}{\kern0pt}\ {\isasymlbrakk}\isaconst{wft}\ \isabound{k}{\isacharsemicolon}{\kern0pt}\ \isaconst{wft}\ \isabound{z}{\isasymrbrakk}\ {\isasymLongrightarrow}\ \isaconst{wft}\ {\isacharparenleft}{\kern0pt}\isavar{P}\ \isabound{k}\ \isabound{z}{\isacharparenright}{\kern0pt}{\isacharsemicolon}{\kern0pt}\ {\isasymAnd}\isabound{{\isasymTheta}}\ \isabound{k}\ \isabound{z}{\isachardot}{\kern0pt}\ {\isasymlbrakk}\isaconst{wfcW}\ {\isacharparenleft}{\kern0pt}\isaconst{wftx}\ \isavar{E}{\isacharparenright}{\kern0pt}\ \isabound{{\isasymTheta}}{\isacharsemicolon}{\kern0pt}\ \isaconst{wft}\ \isabound{k}{\isacharsemicolon}{\kern0pt}\ \isaconst{wft}\ \isabound{z}{\isacharsemicolon}{\kern0pt}\ \isaconst{prf{\isacharunderscore}{\kern0pt}derives{\isachardot}{\kern0pt}entails}\ {\isacharparenleft}{\kern0pt}\isaconst{sri{\isacharunderscore}{\kern0pt}host{\isachardot}{\kern0pt}sri{\isacharunderscore}{\kern0pt}derives}\ \isavar{E}\ \isavar{ar}\ \isavar{ante}\ \isavar{X}\ {\isacharparenleft}{\kern0pt}{\isasymlambda}{\isacharunderscore}{\kern0pt}\ {\isacharunderscore}{\kern0pt}{\isachardot}{\kern0pt}\ {\isacharbrackleft}{\kern0pt}{\isacharbrackright}{\kern0pt}{\isacharparenright}{\kern0pt}{\isacharparenright}{\kern0pt}\ \isabound{{\isasymTheta}}\ {\isacharparenleft}{\kern0pt}\isabound{k}\ \isactrlbold N{\isacharparenright}{\kern0pt}{\isacharsemicolon}{\kern0pt}\ \isaconst{prf{\isacharunderscore}{\kern0pt}derives{\isachardot}{\kern0pt}entails}\ {\isacharparenleft}{\kern0pt}\isaconst{sri{\isacharunderscore}{\kern0pt}host{\isachardot}{\kern0pt}sri{\isacharunderscore}{\kern0pt}derives}\ \isavar{E}\ \isavar{ar}\ \isavar{ante}\ \isavar{X}\ {\isacharparenleft}{\kern0pt}{\isasymlambda}{\isacharunderscore}{\kern0pt}\ {\isacharunderscore}{\kern0pt}{\isachardot}{\kern0pt}\ {\isacharbrackleft}{\kern0pt}{\isacharbrackright}{\kern0pt}{\isacharparenright}{\kern0pt}{\isacharparenright}{\kern0pt}\ \isabound{{\isasymTheta}}\ {\isacharparenleft}{\kern0pt}\isabound{z}\ \isactrlbold N{\isacharparenright}{\kern0pt}{\isacharsemicolon}{\kern0pt}\ \isaconst{prf{\isacharunderscore}{\kern0pt}derives{\isachardot}{\kern0pt}entails}\ {\isacharparenleft}{\kern0pt}\isaconst{sri{\isacharunderscore}{\kern0pt}host{\isachardot}{\kern0pt}sri{\isacharunderscore}{\kern0pt}derives}\ \isavar{E}\ \isavar{ar}\ \isavar{ante}\ \isavar{X}\ {\isacharparenleft}{\kern0pt}{\isasymlambda}{\isacharunderscore}{\kern0pt}\ {\isacharunderscore}{\kern0pt}{\isachardot}{\kern0pt}\ {\isacharbrackleft}{\kern0pt}{\isacharbrackright}{\kern0pt}{\isacharparenright}{\kern0pt}{\isacharparenright}{\kern0pt}\ \isabound{{\isasymTheta}}\ {\isacharparenleft}{\kern0pt}\isaconst{fkiGz}\ \isactrlbold {\isasymcdot}\ \isabound{z}{\isacharparenright}{\kern0pt}{\isacharsemicolon}{\kern0pt}\ \isaconst{prf{\isacharunderscore}{\kern0pt}derives{\isachardot}{\kern0pt}entails}\ {\isacharparenleft}{\kern0pt}\isaconst{sri{\isacharunderscore}{\kern0pt}host{\isachardot}{\kern0pt}sri{\isacharunderscore}{\kern0pt}derives}\ \isavar{E}\ \isavar{ar}\ \isavar{ante}\ \isavar{X}\ {\isacharparenleft}{\kern0pt}{\isasymlambda}{\isacharunderscore}{\kern0pt}\ {\isacharunderscore}{\kern0pt}{\isachardot}{\kern0pt}\ {\isacharbrackleft}{\kern0pt}{\isacharbrackright}{\kern0pt}{\isacharparenright}{\kern0pt}{\isacharparenright}{\kern0pt}\ \isabound{{\isasymTheta}}\ {\isacharparenleft}{\kern0pt}\isaconst{cmp}\ \isaconst{allClIdx}\ \isactrlbold {\isasymcdot}\ \isabound{z}\ \isactrlbold {\isasymcdot}\ {\isacharparenleft}{\kern0pt}\isactrlbold S\ \isabound{k}{\isacharparenright}{\kern0pt}\ \isactrlbold {\isasymnoteq}\ \isactrlbold {\isadigit{0}}{\isacharparenright}{\kern0pt}{\isacharsemicolon}{\kern0pt}\ \isaconst{prf{\isacharunderscore}{\kern0pt}derives{\isachardot}{\kern0pt}entails}\ {\isacharparenleft}{\kern0pt}\isaconst{sri{\isacharunderscore}{\kern0pt}host{\isachardot}{\kern0pt}sri{\isacharunderscore}{\kern0pt}derives}\ \isavar{E}\ \isavar{ar}\ \isavar{ante}\ \isavar{X}\ {\isacharparenleft}{\kern0pt}{\isasymlambda}{\isacharunderscore}{\kern0pt}\ {\isacharunderscore}{\kern0pt}{\isachardot}{\kern0pt}\ {\isacharbrackleft}{\kern0pt}{\isacharbrackright}{\kern0pt}{\isacharparenright}{\kern0pt}{\isacharparenright}{\kern0pt}\ \isabound{{\isasymTheta}}\ {\isacharparenleft}{\kern0pt}\isaconst{HypT}\ \isaconst{trmTr}\ \isabound{z}\ {\isacharparenleft}{\kern0pt}\isaconst{cpFst}\ {\isacharparenleft}{\kern0pt}\isaconst{cpFst}\ \isabound{k}{\isacharparenright}{\kern0pt}{\isacharparenright}{\kern0pt}{\isacharparenright}{\kern0pt}{\isacharsemicolon}{\kern0pt}\ \isaconst{prf{\isacharunderscore}{\kern0pt}derives{\isachardot}{\kern0pt}entails}\ {\isacharparenleft}{\kern0pt}\isaconst{sri{\isacharunderscore}{\kern0pt}host{\isachardot}{\kern0pt}sri{\isacharunderscore}{\kern0pt}derives}\ \isavar{E}\ \isavar{ar}\ \isavar{ante}\ \isavar{X}\ {\isacharparenleft}{\kern0pt}{\isasymlambda}{\isacharunderscore}{\kern0pt}\ {\isacharunderscore}{\kern0pt}{\isachardot}{\kern0pt}\ {\isacharbrackleft}{\kern0pt}{\isacharbrackright}{\kern0pt}{\isacharparenright}{\kern0pt}{\isacharparenright}{\kern0pt}\ \isabound{{\isasymTheta}}\ {\isacharparenleft}{\kern0pt}\isaconst{c{\isadigit{3}}{\isacharunderscore}{\kern0pt}exG{\isachardot}{\kern0pt}c{\isadigit{3}}AllT}\ \isavar{kH}\ {\isacharparenleft}{\kern0pt}\isaconst{cpSnd}\ \isabound{k}{\isacharparenright}{\kern0pt}{\isacharparenright}{\kern0pt}{\isacharsemicolon}{\kern0pt}\ \isaconst{prf{\isacharunderscore}{\kern0pt}derives{\isachardot}{\kern0pt}entails}\ {\isacharparenleft}{\kern0pt}\isaconst{sri{\isacharunderscore}{\kern0pt}host{\isachardot}{\kern0pt}sri{\isacharunderscore}{\kern0pt}derives}\ \isavar{E}\ \isavar{ar}\ \isavar{ante}\ \isavar{X}\ {\isacharparenleft}{\kern0pt}{\isasymlambda}{\isacharunderscore}{\kern0pt}\ {\isacharunderscore}{\kern0pt}{\isachardot}{\kern0pt}\ {\isacharbrackleft}{\kern0pt}{\isacharbrackright}{\kern0pt}{\isacharparenright}{\kern0pt}{\isacharparenright}{\kern0pt}\ \isabound{{\isasymTheta}}\ {\isacharparenleft}{\kern0pt}\isaconst{cmp}\ {\isacharparenleft}{\kern0pt}\isaconst{validChkD}\ \isavar{Dt}{\isacharparenright}{\kern0pt}\ \isactrlbold {\isasymcdot}\ {\isacharparenleft}{\kern0pt}\isactrlbold S\ \isabound{k}{\isacharparenright}{\kern0pt}\ \isactrlbold {\isasymcdot}\ {\isacharparenleft}{\kern0pt}\isactrlbold S\ \isabound{k}{\isacharparenright}{\kern0pt}\ \isactrlbold {\isacharequal}{\kern0pt}\ \isactrlbold n\isaconst{Suc}\ {\isadigit{0}}{\isacharparenright}{\kern0pt}{\isacharsemicolon}{\kern0pt}\ \isaconst{prf{\isacharunderscore}{\kern0pt}derives{\isachardot}{\kern0pt}entails}\ {\isacharparenleft}{\kern0pt}\isaconst{sri{\isacharunderscore}{\kern0pt}host{\isachardot}{\kern0pt}sri{\isacharunderscore}{\kern0pt}derives}\ \isavar{E}\ \isavar{ar}\ \isavar{ante}\ \isavar{X}\ {\isacharparenleft}{\kern0pt}{\isasymlambda}{\isacharunderscore}{\kern0pt}\ {\isacharunderscore}{\kern0pt}{\isachardot}{\kern0pt}\ {\isacharbrackleft}{\kern0pt}{\isacharbrackright}{\kern0pt}{\isacharparenright}{\kern0pt}{\isacharparenright}{\kern0pt}\ \isabound{{\isasymTheta}}\ {\isacharparenleft}{\kern0pt}\isavar{P}\ \isabound{k}\ \isabound{z}{\isacharparenright}{\kern0pt}{\isasymrbrakk}\ {\isasymLongrightarrow}\ \isaconst{prf{\isacharunderscore}{\kern0pt}derives{\isachardot}{\kern0pt}entails}\ {\isacharparenleft}{\kern0pt}\isaconst{sri{\isacharunderscore}{\kern0pt}host{\isachardot}{\kern0pt}sri{\isacharunderscore}{\kern0pt}derives}\ \isavar{E}\ \isavar{ar}\ \isavar{ante}\ \isavar{X}\ {\isacharparenleft}{\kern0pt}{\isasymlambda}{\isacharunderscore}{\kern0pt}\ {\isacharunderscore}{\kern0pt}{\isachardot}{\kern0pt}\ {\isacharbrackleft}{\kern0pt}{\isacharbrackright}{\kern0pt}{\isacharparenright}{\kern0pt}{\isacharparenright}{\kern0pt}\ \isabound{{\isasymTheta}}\ {\isacharparenleft}{\kern0pt}\isaconst{tV}\ \isaconst{trmTr}\ {\isacharparenleft}{\kern0pt}\isaconst{iSubM}\ \isabound{z}\ {\isacharparenleft}{\kern0pt}\isaconst{cpSnd}\ {\isacharparenleft}{\kern0pt}\isaconst{cpFst}\ \isabound{k}{\isacharparenright}{\kern0pt}{\isacharparenright}{\kern0pt}{\isacharparenright}{\kern0pt}\ {\isacharparenleft}{\kern0pt}\isactrlbold n\isaconst{Suc}\ {\isadigit{0}}{\isacharparenright}{\kern0pt}{\isacharparenright}{\kern0pt}{\isasymrbrakk}\ {\isasymLongrightarrow}\ \isaconst{c{\isadigit{3}}{\isacharunderscore}{\kern0pt}exG{\isachardot}{\kern0pt}c{\isadigit{3}}Snd}\ \isavar{E}\ \isavar{ar}\ \isavar{ante}\ \isavar{X}\ \isavar{kH}\ \isavar{Dt}\ \isavar{idx}}%
}%
\SNIP{SIGA-Paper-Statements:thm:c3-tr-ind+1-0}{%
\isakeywordONE{thm}\isamarkupfalse%
\ c{\isadigit{3}}{\isacharunderscore}{\kern0pt}tr{\isacharunderscore}{\kern0pt}ind%
\isanewline%
}%
\SNIP{SIGA-Paper-Statements:thm:c3-tr-ind+1-1}{%
\isa{{\isasymlbrakk}\isaconst{c{\isadigit{3}}{\isacharunderscore}{\kern0pt}exG}\ \isavar{slt}\ \isavar{sR}\ \isavar{E}\ \isavar{ar}\ \isavar{lv}\ \isavar{ante}\ \isavar{X}\ \isavar{kU}\ \isavar{kH}{\isacharsemicolon}{\kern0pt}\ \isaconst{wfcW}\ {\isacharparenleft}{\kern0pt}\isaconst{wftx}\ \isavar{E}{\isacharparenright}{\kern0pt}\ \isavar{{\isasymGamma}}{\isacharsemicolon}{\kern0pt}\ \isaconst{wft}\ \isavar{c}{\isacharsemicolon}{\kern0pt}\ \isaconst{prf{\isacharunderscore}{\kern0pt}derives{\isachardot}{\kern0pt}entails}\ {\isacharparenleft}{\kern0pt}\isaconst{sri{\isacharunderscore}{\kern0pt}host{\isachardot}{\kern0pt}sri{\isacharunderscore}{\kern0pt}derives}\ \isavar{E}\ \isavar{ar}\ \isavar{ante}\ \isavar{X}\ {\isacharparenleft}{\kern0pt}{\isasymlambda}{\isacharunderscore}{\kern0pt}\ {\isacharunderscore}{\kern0pt}{\isachardot}{\kern0pt}\ {\isacharbrackleft}{\kern0pt}{\isacharbrackright}{\kern0pt}{\isacharparenright}{\kern0pt}{\isacharparenright}{\kern0pt}\ \isavar{{\isasymGamma}}\ {\isacharparenleft}{\kern0pt}\isaconst{trmTr}\ \isactrlbold {\isasymcdot}\ \isavar{x}{\isacharparenright}{\kern0pt}{\isacharsemicolon}{\kern0pt}\ \isaconst{prf{\isacharunderscore}{\kern0pt}derives{\isachardot}{\kern0pt}entails}\ {\isacharparenleft}{\kern0pt}\isaconst{sri{\isacharunderscore}{\kern0pt}host{\isachardot}{\kern0pt}sri{\isacharunderscore}{\kern0pt}derives}\ \isavar{E}\ \isavar{ar}\ \isavar{ante}\ \isavar{X}\ {\isacharparenleft}{\kern0pt}{\isasymlambda}{\isacharunderscore}{\kern0pt}\ {\isacharunderscore}{\kern0pt}{\isachardot}{\kern0pt}\ {\isacharbrackleft}{\kern0pt}{\isacharbrackright}{\kern0pt}{\isacharparenright}{\kern0pt}{\isacharparenright}{\kern0pt}\ \isavar{{\isasymGamma}}\ {\isacharparenleft}{\kern0pt}\isavar{x}\ \isactrlbold N{\isacharparenright}{\kern0pt}{\isacharsemicolon}{\kern0pt}\ \isaconst{wft}\ \isavar{x}{\isacharsemicolon}{\kern0pt}\ {\isasymAnd}\isabound{{\isasymDelta}}\ \isabound{z}{\isachardot}{\kern0pt}\ {\isasymlbrakk}\isaconst{wfcW}\ {\isacharparenleft}{\kern0pt}\isaconst{wftx}\ \isavar{E}{\isacharparenright}{\kern0pt}\ \isabound{{\isasymDelta}}{\isacharsemicolon}{\kern0pt}\ {\isasymAnd}\isabound{{\isasymphi}}{\isachardot}{\kern0pt}\ \isaconst{prf{\isacharunderscore}{\kern0pt}derives{\isachardot}{\kern0pt}entails}\ {\isacharparenleft}{\kern0pt}\isaconst{sri{\isacharunderscore}{\kern0pt}host{\isachardot}{\kern0pt}sri{\isacharunderscore}{\kern0pt}derives}\ \isavar{E}\ \isavar{ar}\ \isavar{ante}\ \isavar{X}\ {\isacharparenleft}{\kern0pt}{\isasymlambda}{\isacharunderscore}{\kern0pt}\ {\isacharunderscore}{\kern0pt}{\isachardot}{\kern0pt}\ {\isacharbrackleft}{\kern0pt}{\isacharbrackright}{\kern0pt}{\isacharparenright}{\kern0pt}{\isacharparenright}{\kern0pt}\ \isavar{{\isasymGamma}}\ \isabound{{\isasymphi}}\ {\isasymLongrightarrow}\ \isaconst{prf{\isacharunderscore}{\kern0pt}derives{\isachardot}{\kern0pt}entails}\ {\isacharparenleft}{\kern0pt}\isaconst{sri{\isacharunderscore}{\kern0pt}host{\isachardot}{\kern0pt}sri{\isacharunderscore}{\kern0pt}derives}\ \isavar{E}\ \isavar{ar}\ \isavar{ante}\ \isavar{X}\ {\isacharparenleft}{\kern0pt}{\isasymlambda}{\isacharunderscore}{\kern0pt}\ {\isacharunderscore}{\kern0pt}{\isachardot}{\kern0pt}\ {\isacharbrackleft}{\kern0pt}{\isacharbrackright}{\kern0pt}{\isacharparenright}{\kern0pt}{\isacharparenright}{\kern0pt}\ \isabound{{\isasymDelta}}\ \isabound{{\isasymphi}}{\isacharsemicolon}{\kern0pt}\ \isaconst{wft}\ \isabound{z}{\isacharsemicolon}{\kern0pt}\ \isaconst{prf{\isacharunderscore}{\kern0pt}derives{\isachardot}{\kern0pt}entails}\ {\isacharparenleft}{\kern0pt}\isaconst{sri{\isacharunderscore}{\kern0pt}host{\isachardot}{\kern0pt}sri{\isacharunderscore}{\kern0pt}derives}\ \isavar{E}\ \isavar{ar}\ \isavar{ante}\ \isavar{X}\ {\isacharparenleft}{\kern0pt}{\isasymlambda}{\isacharunderscore}{\kern0pt}\ {\isacharunderscore}{\kern0pt}{\isachardot}{\kern0pt}\ {\isacharbrackleft}{\kern0pt}{\isacharbrackright}{\kern0pt}{\isacharparenright}{\kern0pt}{\isacharparenright}{\kern0pt}\ \isabound{{\isasymDelta}}\ {\isacharparenleft}{\kern0pt}\isabound{z}\ \isactrlbold N{\isacharparenright}{\kern0pt}{\isacharsemicolon}{\kern0pt}\ \isaconst{wft}\ {\isacharparenleft}{\kern0pt}\isaconst{case{\isacharunderscore}{\kern0pt}nat}\ \isabound{z}\ {\isacharparenleft}{\kern0pt}\isaconst{case{\isacharunderscore}{\kern0pt}nat}\ {\isacharparenleft}{\kern0pt}\isactrlbold {\isasymlambda}\isavar{c}{\isacharparenright}{\kern0pt}\ \isaconst{trmVar}{\isacharparenright}{\kern0pt}\ {\isasymdownharpoonleft}\ \isaconst{trPhi}{\isacharparenright}{\kern0pt}{\isacharsemicolon}{\kern0pt}\ \isaconst{prf{\isacharunderscore}{\kern0pt}derives{\isachardot}{\kern0pt}entails}\ {\isacharparenleft}{\kern0pt}\isaconst{sri{\isacharunderscore}{\kern0pt}host{\isachardot}{\kern0pt}sri{\isacharunderscore}{\kern0pt}derives}\ \isavar{E}\ \isavar{ar}\ \isavar{ante}\ \isavar{X}\ {\isacharparenleft}{\kern0pt}{\isasymlambda}{\isacharunderscore}{\kern0pt}\ {\isacharunderscore}{\kern0pt}{\isachardot}{\kern0pt}\ {\isacharbrackleft}{\kern0pt}{\isacharbrackright}{\kern0pt}{\isacharparenright}{\kern0pt}{\isacharparenright}{\kern0pt}\ \isabound{{\isasymDelta}}\ {\isacharparenleft}{\kern0pt}\isaconst{case{\isacharunderscore}{\kern0pt}nat}\ \isabound{z}\ {\isacharparenleft}{\kern0pt}\isaconst{case{\isacharunderscore}{\kern0pt}nat}\ {\isacharparenleft}{\kern0pt}\isactrlbold {\isasymlambda}\isavar{c}{\isacharparenright}{\kern0pt}\ \isaconst{trmVar}{\isacharparenright}{\kern0pt}\ {\isasymdownharpoonleft}\ \isaconst{trPhi}{\isacharparenright}{\kern0pt}{\isasymrbrakk}\ {\isasymLongrightarrow}\ \isaconst{prf{\isacharunderscore}{\kern0pt}derives{\isachardot}{\kern0pt}entails}\ {\isacharparenleft}{\kern0pt}\isaconst{sri{\isacharunderscore}{\kern0pt}host{\isachardot}{\kern0pt}sri{\isacharunderscore}{\kern0pt}derives}\ \isavar{E}\ \isavar{ar}\ \isavar{ante}\ \isavar{X}\ {\isacharparenleft}{\kern0pt}{\isasymlambda}{\isacharunderscore}{\kern0pt}\ {\isacharunderscore}{\kern0pt}{\isachardot}{\kern0pt}\ {\isacharbrackleft}{\kern0pt}{\isacharbrackright}{\kern0pt}{\isacharparenright}{\kern0pt}{\isacharparenright}{\kern0pt}\ \isabound{{\isasymDelta}}\ {\isacharparenleft}{\kern0pt}\isaconst{bsub}\ \isabound{z}\ \isavar{c}{\isacharparenright}{\kern0pt}{\isasymrbrakk}\ {\isasymLongrightarrow}\ \isaconst{prf{\isacharunderscore}{\kern0pt}derives{\isachardot}{\kern0pt}entails}\ {\isacharparenleft}{\kern0pt}\isaconst{sri{\isacharunderscore}{\kern0pt}host{\isachardot}{\kern0pt}sri{\isacharunderscore}{\kern0pt}derives}\ \isavar{E}\ \isavar{ar}\ \isavar{ante}\ \isavar{X}\ {\isacharparenleft}{\kern0pt}{\isasymlambda}{\isacharunderscore}{\kern0pt}\ {\isacharunderscore}{\kern0pt}{\isachardot}{\kern0pt}\ {\isacharbrackleft}{\kern0pt}{\isacharbrackright}{\kern0pt}{\isacharparenright}{\kern0pt}{\isacharparenright}{\kern0pt}\ \isavar{{\isasymGamma}}\ {\isacharparenleft}{\kern0pt}\isaconst{bsub}\ \isavar{x}\ \isavar{c}{\isacharparenright}{\kern0pt}}%
}%
\SNIP{SIGA-Paper-Statements:thm:c3-T-gen+1-0}{%
\isakeywordONE{thm}\isamarkupfalse%
\ c{\isadigit{3}}{\isacharunderscore}{\kern0pt}T{\isacharunderscore}{\kern0pt}gen%
\isanewline%
}%
\SNIP{SIGA-Paper-Statements:thm:c3-T-gen+1-1}{%
\isa{{\isasymlbrakk}\isaconst{c{\isadigit{3}}{\isacharunderscore}{\kern0pt}exG}\ \isavar{slt}\ \isavar{sR}\ \isavar{E}\ \isavar{ar}\ \isavar{lv}\ \isavar{ante}\ \isavar{X}\ \isavar{kU}\ \isavar{kH}{\isacharsemicolon}{\kern0pt}\ \isaconst{fcTp}\ \isavar{G}\ \isavar{Q}\ \isavar{B{\isadigit{1}}{\isachardot}{\kern0pt}{\isadigit{0}}}\ \isavar{PHI}\ \isavar{S{\isadigit{0}}L}\ \isavar{H}\ \isavar{S{\isadigit{0}}{\isachardot}{\kern0pt}{\isadigit{0}}}{\isacharsemicolon}{\kern0pt}\ \isaconst{wfcW}\ {\isacharparenleft}{\kern0pt}\isaconst{wftx}\ \isavar{E}{\isacharparenright}{\kern0pt}\ \isavar{{\isasymGamma}}{\isacharsemicolon}{\kern0pt}\ \isaconst{prf{\isacharunderscore}{\kern0pt}derives{\isachardot}{\kern0pt}entails}\ {\isacharparenleft}{\kern0pt}\isaconst{sri{\isacharunderscore}{\kern0pt}host{\isachardot}{\kern0pt}sri{\isacharunderscore}{\kern0pt}derives}\ \isavar{E}\ \isavar{ar}\ \isavar{ante}\ \isavar{X}\ {\isacharparenleft}{\kern0pt}{\isasymlambda}{\isacharunderscore}{\kern0pt}\ {\isacharunderscore}{\kern0pt}{\isachardot}{\kern0pt}\ {\isacharbrackleft}{\kern0pt}{\isacharbrackright}{\kern0pt}{\isacharparenright}{\kern0pt}{\isacharparenright}{\kern0pt}\ \isavar{{\isasymGamma}}\ {\isacharparenleft}{\kern0pt}\isavar{m}\ \isactrlbold N{\isacharparenright}{\kern0pt}{\isacharsemicolon}{\kern0pt}\ \isaconst{wft}\ \isavar{m}{\isacharsemicolon}{\kern0pt}\ \isaconst{prf{\isacharunderscore}{\kern0pt}derives{\isachardot}{\kern0pt}entails}\ {\isacharparenleft}{\kern0pt}\isaconst{sri{\isacharunderscore}{\kern0pt}host{\isachardot}{\kern0pt}sri{\isacharunderscore}{\kern0pt}derives}\ \isavar{E}\ \isavar{ar}\ \isavar{ante}\ \isavar{X}\ {\isacharparenleft}{\kern0pt}{\isasymlambda}{\isacharunderscore}{\kern0pt}\ {\isacharunderscore}{\kern0pt}{\isachardot}{\kern0pt}\ {\isacharbrackleft}{\kern0pt}{\isacharbrackright}{\kern0pt}{\isacharparenright}{\kern0pt}{\isacharparenright}{\kern0pt}\ \isavar{{\isasymGamma}}\ \isavar{H}{\isacharsemicolon}{\kern0pt}\ \isaconst{prf{\isacharunderscore}{\kern0pt}derives{\isachardot}{\kern0pt}entails}\ {\isacharparenleft}{\kern0pt}\isaconst{sri{\isacharunderscore}{\kern0pt}host{\isachardot}{\kern0pt}sri{\isacharunderscore}{\kern0pt}derives}\ \isavar{E}\ \isavar{ar}\ \isavar{ante}\ \isavar{X}\ {\isacharparenleft}{\kern0pt}{\isasymlambda}{\isacharunderscore}{\kern0pt}\ {\isacharunderscore}{\kern0pt}{\isachardot}{\kern0pt}\ {\isacharbrackleft}{\kern0pt}{\isacharbrackright}{\kern0pt}{\isacharparenright}{\kern0pt}{\isacharparenright}{\kern0pt}\ \isavar{{\isasymGamma}}\ {\isacharparenleft}{\kern0pt}\isaconst{c{\isadigit{3}}{\isacharunderscore}{\kern0pt}exG{\isachardot}{\kern0pt}c{\isadigit{3}}Clo}\ \isavar{kU}\ \isavar{Q}\ \isavar{PHI}\ \isavar{S{\isadigit{0}}L}{\isacharparenright}{\kern0pt}{\isacharsemicolon}{\kern0pt}\ \isaconst{prf{\isacharunderscore}{\kern0pt}derives{\isachardot}{\kern0pt}entails}\ {\isacharparenleft}{\kern0pt}\isaconst{sri{\isacharunderscore}{\kern0pt}host{\isachardot}{\kern0pt}sri{\isacharunderscore}{\kern0pt}derives}\ \isavar{E}\ \isavar{ar}\ \isavar{ante}\ \isavar{X}\ {\isacharparenleft}{\kern0pt}{\isasymlambda}{\isacharunderscore}{\kern0pt}\ {\isacharunderscore}{\kern0pt}{\isachardot}{\kern0pt}\ {\isacharbrackleft}{\kern0pt}{\isacharbrackright}{\kern0pt}{\isacharparenright}{\kern0pt}{\isacharparenright}{\kern0pt}\ \isavar{{\isasymGamma}}\ {\isacharparenleft}{\kern0pt}\isaconst{trV}\ {\isacharparenleft}{\kern0pt}\isaconst{mkAppS}\ \isavar{G}\ {\isacharparenleft}{\kern0pt}\isaconst{trNumC}\ \isavar{m}{\isacharparenright}{\kern0pt}{\isacharparenright}{\kern0pt}\ {\isacharparenleft}{\kern0pt}\isactrlbold n\isaconst{Suc}\ {\isadigit{0}}{\isacharparenright}{\kern0pt}{\isacharparenright}{\kern0pt}{\isasymrbrakk}\ {\isasymLongrightarrow}\ \isaconst{prf{\isacharunderscore}{\kern0pt}derives{\isachardot}{\kern0pt}entails}\ {\isacharparenleft}{\kern0pt}\isaconst{sri{\isacharunderscore}{\kern0pt}host{\isachardot}{\kern0pt}sri{\isacharunderscore}{\kern0pt}derives}\ \isavar{E}\ \isavar{ar}\ \isavar{ante}\ \isavar{X}\ {\isacharparenleft}{\kern0pt}{\isasymlambda}{\isacharunderscore}{\kern0pt}\ {\isacharunderscore}{\kern0pt}{\isachardot}{\kern0pt}\ {\isacharbrackleft}{\kern0pt}{\isacharbrackright}{\kern0pt}{\isacharparenright}{\kern0pt}{\isacharparenright}{\kern0pt}\ \isavar{{\isasymGamma}}\ {\isacharparenleft}{\kern0pt}\isaconst{trV}\ {\isacharparenleft}{\kern0pt}\isaconst{mkAppS}\ \isavar{Q}\ {\isacharparenleft}{\kern0pt}\isaconst{trNumC}\ \isavar{m}{\isacharparenright}{\kern0pt}{\isacharparenright}{\kern0pt}\ {\isacharparenleft}{\kern0pt}\isactrlbold n\isaconst{Suc}\ {\isadigit{0}}{\isacharparenright}{\kern0pt}{\isacharparenright}{\kern0pt}}%
}%
\SNIP{SIGA-Paper-Statements:thm:c3-GAP-I+1-0}{%
\isakeywordONE{thm}\isamarkupfalse%
\ c{\isadigit{3}}{\isacharunderscore}{\kern0pt}GAP{\isacharunderscore}{\kern0pt}I%
\isanewline%
}%
\SNIP{SIGA-Paper-Statements:thm:c3-GAP-I+1-1}{%
\isa{{\isasymlbrakk}\isaconst{c{\isadigit{3}}{\isacharunderscore}{\kern0pt}exG}\ \isavar{slt}\ \isavar{sR}\ \isavar{E}\ \isavar{ar}\ \isavar{lv}\ \isavar{ante}\ \isavar{X}\ \isavar{kU}\ \isavar{kH}{\isacharsemicolon}{\kern0pt}\ \isaconst{fcPS}\ \isavar{L}{\isacharsemicolon}{\kern0pt}\ \isaconst{fcPS}\ \isavar{R}{\isacharsemicolon}{\kern0pt}\ \isaconst{fcPS}\ \isavar{Gt}{\isacharsemicolon}{\kern0pt}\ \isaconst{fcPS}\ \isavar{Sg}{\isacharsemicolon}{\kern0pt}\ \isaconst{Syntax{\isacharunderscore}{\kern0pt}Term{\isachardot}{\kern0pt}closed}\ \isavar{v}{\isacharsemicolon}{\kern0pt}\ \isaconst{wft}\ \isavar{v}{\isacharsemicolon}{\kern0pt}\ {\isasymAnd}\isabound{{\isasymDelta}}{\isachardot}{\kern0pt}\ \isaconst{entails}\ \isabound{{\isasymDelta}}\ {\isacharparenleft}{\kern0pt}\isavar{v}\ \isactrlbold N{\isacharparenright}{\kern0pt}{\isacharsemicolon}{\kern0pt}\ \isaconst{wfcW}\ {\isacharparenleft}{\kern0pt}\isaconst{wftx}\ \isavar{E}{\isacharparenright}{\kern0pt}\ \isavar{{\isasymGamma}}{\isacharsemicolon}{\kern0pt}\ \isaconst{prf{\isacharunderscore}{\kern0pt}derives{\isachardot}{\kern0pt}entails}\ {\isacharparenleft}{\kern0pt}\isaconst{sri{\isacharunderscore}{\kern0pt}host{\isachardot}{\kern0pt}sri{\isacharunderscore}{\kern0pt}derives}\ \isavar{E}\ \isavar{ar}\ \isavar{ante}\ \isavar{X}\ {\isacharparenleft}{\kern0pt}{\isasymlambda}{\isacharunderscore}{\kern0pt}\ {\isacharunderscore}{\kern0pt}{\isachardot}{\kern0pt}\ {\isacharbrackleft}{\kern0pt}{\isacharbrackright}{\kern0pt}{\isacharparenright}{\kern0pt}{\isacharparenright}{\kern0pt}\ \isavar{{\isasymGamma}}\ {\isacharparenleft}{\kern0pt}\isavar{p}\ \isactrlbold N{\isacharparenright}{\kern0pt}{\isacharsemicolon}{\kern0pt}\ \isaconst{prf{\isacharunderscore}{\kern0pt}derives{\isachardot}{\kern0pt}entails}\ {\isacharparenleft}{\kern0pt}\isaconst{sri{\isacharunderscore}{\kern0pt}host{\isachardot}{\kern0pt}sri{\isacharunderscore}{\kern0pt}derives}\ \isavar{E}\ \isavar{ar}\ \isavar{ante}\ \isavar{X}\ {\isacharparenleft}{\kern0pt}{\isasymlambda}{\isacharunderscore}{\kern0pt}\ {\isacharunderscore}{\kern0pt}{\isachardot}{\kern0pt}\ {\isacharbrackleft}{\kern0pt}{\isacharbrackright}{\kern0pt}{\isacharparenright}{\kern0pt}{\isacharparenright}{\kern0pt}\ \isavar{{\isasymGamma}}\ {\isacharparenleft}{\kern0pt}\isavar{G}\ \isactrlbold N{\isacharparenright}{\kern0pt}{\isacharsemicolon}{\kern0pt}\ \isaconst{prf{\isacharunderscore}{\kern0pt}derives{\isachardot}{\kern0pt}entails}\ {\isacharparenleft}{\kern0pt}\isaconst{sri{\isacharunderscore}{\kern0pt}host{\isachardot}{\kern0pt}sri{\isacharunderscore}{\kern0pt}derives}\ \isavar{E}\ \isavar{ar}\ \isavar{ante}\ \isavar{X}\ {\isacharparenleft}{\kern0pt}{\isasymlambda}{\isacharunderscore}{\kern0pt}\ {\isacharunderscore}{\kern0pt}{\isachardot}{\kern0pt}\ {\isacharbrackleft}{\kern0pt}{\isacharbrackright}{\kern0pt}{\isacharparenright}{\kern0pt}{\isacharparenright}{\kern0pt}\ \isavar{{\isasymGamma}}\ {\isacharparenleft}{\kern0pt}\isavar{Q}\ \isactrlbold N{\isacharparenright}{\kern0pt}{\isacharsemicolon}{\kern0pt}\ \isaconst{wft}\ \isavar{p}{\isacharsemicolon}{\kern0pt}\ \isaconst{wft}\ \isavar{G}{\isacharsemicolon}{\kern0pt}\ \isaconst{wft}\ \isavar{Q}{\isacharsemicolon}{\kern0pt}\ {\isasymAnd}\isabound{{\isasymDelta}}\ \isabound{c}{\isachardot}{\kern0pt}\ {\isasymlbrakk}\isaconst{wfcW}\ {\isacharparenleft}{\kern0pt}\isaconst{wftx}\ \isavar{E}{\isacharparenright}{\kern0pt}\ \isabound{{\isasymDelta}}{\isacharsemicolon}{\kern0pt}\ {\isasymAnd}\isabound{{\isasymphi}}{\isachardot}{\kern0pt}\ \isaconst{prf{\isacharunderscore}{\kern0pt}derives{\isachardot}{\kern0pt}entails}\ {\isacharparenleft}{\kern0pt}\isaconst{sri{\isacharunderscore}{\kern0pt}host{\isachardot}{\kern0pt}sri{\isacharunderscore}{\kern0pt}derives}\ \isavar{E}\ \isavar{ar}\ \isavar{ante}\ \isavar{X}\ {\isacharparenleft}{\kern0pt}{\isasymlambda}{\isacharunderscore}{\kern0pt}\ {\isacharunderscore}{\kern0pt}{\isachardot}{\kern0pt}\ {\isacharbrackleft}{\kern0pt}{\isacharbrackright}{\kern0pt}{\isacharparenright}{\kern0pt}{\isacharparenright}{\kern0pt}\ \isavar{{\isasymGamma}}\ \isabound{{\isasymphi}}\ {\isasymLongrightarrow}\ \isaconst{prf{\isacharunderscore}{\kern0pt}derives{\isachardot}{\kern0pt}entails}\ {\isacharparenleft}{\kern0pt}\isaconst{sri{\isacharunderscore}{\kern0pt}host{\isachardot}{\kern0pt}sri{\isacharunderscore}{\kern0pt}derives}\ \isavar{E}\ \isavar{ar}\ \isavar{ante}\ \isavar{X}\ {\isacharparenleft}{\kern0pt}{\isasymlambda}{\isacharunderscore}{\kern0pt}\ {\isacharunderscore}{\kern0pt}{\isachardot}{\kern0pt}\ {\isacharbrackleft}{\kern0pt}{\isacharbrackright}{\kern0pt}{\isacharparenright}{\kern0pt}{\isacharparenright}{\kern0pt}\ \isabound{{\isasymDelta}}\ \isabound{{\isasymphi}}{\isacharsemicolon}{\kern0pt}\ \isaconst{wft}\ \isabound{c}{\isacharsemicolon}{\kern0pt}\ \isaconst{prf{\isacharunderscore}{\kern0pt}derives{\isachardot}{\kern0pt}entails}\ {\isacharparenleft}{\kern0pt}\isaconst{sri{\isacharunderscore}{\kern0pt}host{\isachardot}{\kern0pt}sri{\isacharunderscore}{\kern0pt}derives}\ \isavar{E}\ \isavar{ar}\ \isavar{ante}\ \isavar{X}\ {\isacharparenleft}{\kern0pt}{\isasymlambda}{\isacharunderscore}{\kern0pt}\ {\isacharunderscore}{\kern0pt}{\isachardot}{\kern0pt}\ {\isacharbrackleft}{\kern0pt}{\isacharbrackright}{\kern0pt}{\isacharparenright}{\kern0pt}{\isacharparenright}{\kern0pt}\ \isabound{{\isasymDelta}}\ {\isacharparenleft}{\kern0pt}\isabound{c}\ \isactrlbold N{\isacharparenright}{\kern0pt}{\isacharsemicolon}{\kern0pt}\ \isaconst{prf{\isacharunderscore}{\kern0pt}derives{\isachardot}{\kern0pt}entails}\ {\isacharparenleft}{\kern0pt}\isaconst{sri{\isacharunderscore}{\kern0pt}host{\isachardot}{\kern0pt}sri{\isacharunderscore}{\kern0pt}derives}\ \isavar{E}\ \isavar{ar}\ \isavar{ante}\ \isavar{X}\ {\isacharparenleft}{\kern0pt}{\isasymlambda}{\isacharunderscore}{\kern0pt}\ {\isacharunderscore}{\kern0pt}{\isachardot}{\kern0pt}\ {\isacharbrackleft}{\kern0pt}{\isacharbrackright}{\kern0pt}{\isacharparenright}{\kern0pt}{\isacharparenright}{\kern0pt}\ \isabound{{\isasymDelta}}\ {\isacharparenleft}{\kern0pt}\isaconst{cpFst}\ \isavar{p}\ \isactrlbold {\isacharequal}{\kern0pt}\ \isactrlbold {\isadigit{0}}{\isacharparenright}{\kern0pt}{\isacharsemicolon}{\kern0pt}\ \isaconst{prf{\isacharunderscore}{\kern0pt}derives{\isachardot}{\kern0pt}entails}\ {\isacharparenleft}{\kern0pt}\isaconst{sri{\isacharunderscore}{\kern0pt}host{\isachardot}{\kern0pt}sri{\isacharunderscore}{\kern0pt}derives}\ \isavar{E}\ \isavar{ar}\ \isavar{ante}\ \isavar{X}\ {\isacharparenleft}{\kern0pt}{\isasymlambda}{\isacharunderscore}{\kern0pt}\ {\isacharunderscore}{\kern0pt}{\isachardot}{\kern0pt}\ {\isacharbrackleft}{\kern0pt}{\isacharbrackright}{\kern0pt}{\isacharparenright}{\kern0pt}{\isacharparenright}{\kern0pt}\ \isabound{{\isasymDelta}}\ {\isacharparenleft}{\kern0pt}\isaconst{cpSnd}\ {\isacharparenleft}{\kern0pt}\isaconst{cpSnd}\ \isavar{p}{\isacharparenright}{\kern0pt}\ \isactrlbold {\isacharequal}{\kern0pt}\ \isavar{v}{\isacharparenright}{\kern0pt}{\isacharsemicolon}{\kern0pt}\ \isaconst{prf{\isacharunderscore}{\kern0pt}derives{\isachardot}{\kern0pt}entails}\ {\isacharparenleft}{\kern0pt}\isaconst{sri{\isacharunderscore}{\kern0pt}host{\isachardot}{\kern0pt}sri{\isacharunderscore}{\kern0pt}derives}\ \isavar{E}\ \isavar{ar}\ \isavar{ante}\ \isavar{X}\ {\isacharparenleft}{\kern0pt}{\isasymlambda}{\isacharunderscore}{\kern0pt}\ {\isacharunderscore}{\kern0pt}{\isachardot}{\kern0pt}\ {\isacharbrackleft}{\kern0pt}{\isacharbrackright}{\kern0pt}{\isacharparenright}{\kern0pt}{\isacharparenright}{\kern0pt}\ \isabound{{\isasymDelta}}\ {\isacharparenleft}{\kern0pt}\isaconst{cpFst}\ {\isacharparenleft}{\kern0pt}\isaconst{cpSnd}\ \isavar{p}{\isacharparenright}{\kern0pt}\ \isactrlbold {\isacharequal}{\kern0pt}\ \isavar{L}\ \isavar{G}\ \isavar{Q}\ \isabound{c}{\isacharparenright}{\kern0pt}{\isacharsemicolon}{\kern0pt}\ \isaconst{prf{\isacharunderscore}{\kern0pt}derives{\isachardot}{\kern0pt}entails}\ {\isacharparenleft}{\kern0pt}\isaconst{sri{\isacharunderscore}{\kern0pt}host{\isachardot}{\kern0pt}sri{\isacharunderscore}{\kern0pt}derives}\ \isavar{E}\ \isavar{ar}\ \isavar{ante}\ \isavar{X}\ {\isacharparenleft}{\kern0pt}{\isasymlambda}{\isacharunderscore}{\kern0pt}\ {\isacharunderscore}{\kern0pt}{\isachardot}{\kern0pt}\ {\isacharbrackleft}{\kern0pt}{\isacharbrackright}{\kern0pt}{\isacharparenright}{\kern0pt}{\isacharparenright}{\kern0pt}\ \isabound{{\isasymDelta}}\ {\isacharparenleft}{\kern0pt}\isaconst{sigWfGnChk}\ \isactrlbold {\isasymcdot}\ \isavar{Sg}\ \isavar{G}\ \isavar{Q}\ \isabound{c}{\isacharparenright}{\kern0pt}{\isacharsemicolon}{\kern0pt}\ \isaconst{prf{\isacharunderscore}{\kern0pt}derives{\isachardot}{\kern0pt}entails}\ {\isacharparenleft}{\kern0pt}\isaconst{sri{\isacharunderscore}{\kern0pt}host{\isachardot}{\kern0pt}sri{\isacharunderscore}{\kern0pt}derives}\ \isavar{E}\ \isavar{ar}\ \isavar{ante}\ \isavar{X}\ {\isacharparenleft}{\kern0pt}{\isasymlambda}{\isacharunderscore}{\kern0pt}\ {\isacharunderscore}{\kern0pt}{\isachardot}{\kern0pt}\ {\isacharbrackleft}{\kern0pt}{\isacharbrackright}{\kern0pt}{\isacharparenright}{\kern0pt}{\isacharparenright}{\kern0pt}\ \isabound{{\isasymDelta}}\ {\isacharparenleft}{\kern0pt}\isavar{Gt}\ \isavar{G}\ \isavar{Q}\ \isabound{c}\ \isactrlbold {\isasymnoteq}\ \isactrlbold {\isadigit{0}}{\isacharparenright}{\kern0pt}{\isasymrbrakk}\ {\isasymLongrightarrow}\ \isaconst{prf{\isacharunderscore}{\kern0pt}derives{\isachardot}{\kern0pt}entails}\ {\isacharparenleft}{\kern0pt}\isaconst{sri{\isacharunderscore}{\kern0pt}host{\isachardot}{\kern0pt}sri{\isacharunderscore}{\kern0pt}derives}\ \isavar{E}\ \isavar{ar}\ \isavar{ante}\ \isavar{X}\ {\isacharparenleft}{\kern0pt}{\isasymlambda}{\isacharunderscore}{\kern0pt}\ {\isacharunderscore}{\kern0pt}{\isachardot}{\kern0pt}\ {\isacharbrackleft}{\kern0pt}{\isacharbrackright}{\kern0pt}{\isacharparenright}{\kern0pt}{\isacharparenright}{\kern0pt}\ \isabound{{\isasymDelta}}\ {\isacharparenleft}{\kern0pt}\isaconst{trV}\ {\isacharparenleft}{\kern0pt}\isavar{R}\ \isavar{G}\ \isavar{Q}\ \isabound{c}{\isacharparenright}{\kern0pt}\ \isavar{v}{\isacharparenright}{\kern0pt}{\isasymrbrakk}\ {\isasymLongrightarrow}\ \isaconst{prf{\isacharunderscore}{\kern0pt}derives{\isachardot}{\kern0pt}entails}\ {\isacharparenleft}{\kern0pt}\isaconst{sri{\isacharunderscore}{\kern0pt}host{\isachardot}{\kern0pt}sri{\isacharunderscore}{\kern0pt}derives}\ \isavar{E}\ \isavar{ar}\ \isavar{ante}\ \isavar{X}\ {\isacharparenleft}{\kern0pt}{\isasymlambda}{\isacharunderscore}{\kern0pt}\ {\isacharunderscore}{\kern0pt}{\isachardot}{\kern0pt}\ {\isacharbrackleft}{\kern0pt}{\isacharbrackright}{\kern0pt}{\isacharparenright}{\kern0pt}{\isacharparenright}{\kern0pt}\ \isavar{{\isasymGamma}}\ {\isacharparenleft}{\kern0pt}\isaconst{fcGAP}\ \isavar{L}\ \isavar{R}\ \isavar{Gt}\ \isavar{Sg}\ \isavar{v}\ \isavar{G}\ \isavar{Q}\ \isavar{p}{\isacharparenright}{\kern0pt}}%
}%
\SNIP{SIGA-Paper-Statements:thm:c3-arm-clo+1-0}{%
\isakeywordONE{thm}\isamarkupfalse%
\ c{\isadigit{3}}{\isacharunderscore}{\kern0pt}arm{\isacharunderscore}{\kern0pt}clo%
\isanewline%
}%
\SNIP{SIGA-Paper-Statements:thm:c3-arm-clo+1-1}{%
\isa{{\isasymlbrakk}\isaconst{c{\isadigit{3}}{\isacharunderscore}{\kern0pt}exG}\ \isavar{slt}\ \isavar{sR}\ \isavar{E}\ \isavar{ar}\ \isavar{lv}\ \isavar{ante}\ \isavar{X}\ \isavar{kU}\ \isavar{kH}{\isacharsemicolon}{\kern0pt}\ \isaconst{wfcW}\ {\isacharparenleft}{\kern0pt}\isaconst{wftx}\ \isavar{E}{\isacharparenright}{\kern0pt}\ \isavar{{\isasymTheta}}{\isacharsemicolon}{\kern0pt}\ \isaconst{prf{\isacharunderscore}{\kern0pt}derives{\isachardot}{\kern0pt}entails}\ {\isacharparenleft}{\kern0pt}\isaconst{sri{\isacharunderscore}{\kern0pt}host{\isachardot}{\kern0pt}sri{\isacharunderscore}{\kern0pt}derives}\ \isavar{E}\ \isavar{ar}\ \isavar{ante}\ \isavar{X}\ {\isacharparenleft}{\kern0pt}{\isasymlambda}{\isacharunderscore}{\kern0pt}\ {\isacharunderscore}{\kern0pt}{\isachardot}{\kern0pt}\ {\isacharbrackleft}{\kern0pt}{\isacharbrackright}{\kern0pt}{\isacharparenright}{\kern0pt}{\isacharparenright}{\kern0pt}\ \isavar{{\isasymTheta}}\ {\isacharparenleft}{\kern0pt}\isaconst{fcAnd}\ {\isacharparenleft}{\kern0pt}\isaconst{fcDL}\ \isavar{z}\ \isavar{k}\ \isavar{zA}\ \isavar{zB}\ \isavar{ni}\ \isavar{n}{\isacharparenright}{\kern0pt}{\isacharparenright}{\kern0pt}{\isacharsemicolon}{\kern0pt}\ \isaconst{prf{\isacharunderscore}{\kern0pt}derives{\isachardot}{\kern0pt}entails}\ {\isacharparenleft}{\kern0pt}\isaconst{sri{\isacharunderscore}{\kern0pt}host{\isachardot}{\kern0pt}sri{\isacharunderscore}{\kern0pt}derives}\ \isavar{E}\ \isavar{ar}\ \isavar{ante}\ \isavar{X}\ {\isacharparenleft}{\kern0pt}{\isasymlambda}{\isacharunderscore}{\kern0pt}\ {\isacharunderscore}{\kern0pt}{\isachardot}{\kern0pt}\ {\isacharbrackleft}{\kern0pt}{\isacharbrackright}{\kern0pt}{\isacharparenright}{\kern0pt}{\isacharparenright}{\kern0pt}\ \isavar{{\isasymTheta}}\ {\isacharparenleft}{\kern0pt}\isaconst{c{\isadigit{3}}{\isacharunderscore}{\kern0pt}exG{\isachardot}{\kern0pt}c{\isadigit{3}}AllT}\ \isavar{kH}\ {\isacharparenleft}{\kern0pt}\isaconst{cpSnd}\ \isavar{k}{\isacharparenright}{\kern0pt}{\isacharparenright}{\kern0pt}{\isacharsemicolon}{\kern0pt}\ \isaconst{prf{\isacharunderscore}{\kern0pt}derives{\isachardot}{\kern0pt}entails}\ {\isacharparenleft}{\kern0pt}\isaconst{sri{\isacharunderscore}{\kern0pt}host{\isachardot}{\kern0pt}sri{\isacharunderscore}{\kern0pt}derives}\ \isavar{E}\ \isavar{ar}\ \isavar{ante}\ \isavar{X}\ {\isacharparenleft}{\kern0pt}{\isasymlambda}{\isacharunderscore}{\kern0pt}\ {\isacharunderscore}{\kern0pt}{\isachardot}{\kern0pt}\ {\isacharbrackleft}{\kern0pt}{\isacharbrackright}{\kern0pt}{\isacharparenright}{\kern0pt}{\isacharparenright}{\kern0pt}\ \isavar{{\isasymTheta}}\ {\isacharparenleft}{\kern0pt}\isaconst{cmp}\ {\isacharparenleft}{\kern0pt}\isaconst{validChkD}\ {\isacharparenleft}{\kern0pt}\isaconst{drvChkIdxG}\ {\isacharparenleft}{\kern0pt}\isaconst{drvChkList}\ {\isacharat}{\kern0pt}\ {\isacharbrackleft}{\kern0pt}\isaconst{chkGfixIdx}{\isacharbrackright}{\kern0pt}{\isacharparenright}{\kern0pt}{\isacharparenright}{\kern0pt}{\isacharparenright}{\kern0pt}\ \isactrlbold {\isasymcdot}\ {\isacharparenleft}{\kern0pt}\isactrlbold S\ \isavar{k}{\isacharparenright}{\kern0pt}\ \isactrlbold {\isasymcdot}\ {\isacharparenleft}{\kern0pt}\isactrlbold S\ \isavar{k}{\isacharparenright}{\kern0pt}\ \isactrlbold {\isacharequal}{\kern0pt}\ \isactrlbold n\isaconst{Suc}\ {\isadigit{0}}{\isacharparenright}{\kern0pt}{\isacharsemicolon}{\kern0pt}\ \isaconst{prf{\isacharunderscore}{\kern0pt}derives{\isachardot}{\kern0pt}entails}\ {\isacharparenleft}{\kern0pt}\isaconst{sri{\isacharunderscore}{\kern0pt}host{\isachardot}{\kern0pt}sri{\isacharunderscore}{\kern0pt}derives}\ \isavar{E}\ \isavar{ar}\ \isavar{ante}\ \isavar{X}\ {\isacharparenleft}{\kern0pt}{\isasymlambda}{\isacharunderscore}{\kern0pt}\ {\isacharunderscore}{\kern0pt}{\isachardot}{\kern0pt}\ {\isacharbrackleft}{\kern0pt}{\isacharbrackright}{\kern0pt}{\isacharparenright}{\kern0pt}{\isacharparenright}{\kern0pt}\ \isavar{{\isasymTheta}}\ {\isacharparenleft}{\kern0pt}\isaconst{cmp}\ \isaconst{allClIdx}\ \isactrlbold {\isasymcdot}\ \isavar{z}\ \isactrlbold {\isasymcdot}\ {\isacharparenleft}{\kern0pt}\isactrlbold S\ \isavar{k}{\isacharparenright}{\kern0pt}\ \isactrlbold {\isasymnoteq}\ \isactrlbold {\isadigit{0}}{\isacharparenright}{\kern0pt}{\isacharsemicolon}{\kern0pt}\ \isaconst{prf{\isacharunderscore}{\kern0pt}derives{\isachardot}{\kern0pt}entails}\ {\isacharparenleft}{\kern0pt}\isaconst{sri{\isacharunderscore}{\kern0pt}host{\isachardot}{\kern0pt}sri{\isacharunderscore}{\kern0pt}derives}\ \isavar{E}\ \isavar{ar}\ \isavar{ante}\ \isavar{X}\ {\isacharparenleft}{\kern0pt}{\isasymlambda}{\isacharunderscore}{\kern0pt}\ {\isacharunderscore}{\kern0pt}{\isachardot}{\kern0pt}\ {\isacharbrackleft}{\kern0pt}{\isacharbrackright}{\kern0pt}{\isacharparenright}{\kern0pt}{\isacharparenright}{\kern0pt}\ \isavar{{\isasymTheta}}\ {\isacharparenleft}{\kern0pt}\isaconst{HypT}\ \isaconst{trmTr}\ \isavar{z}\ {\isacharparenleft}{\kern0pt}\isaconst{cpFst}\ {\isacharparenleft}{\kern0pt}\isaconst{cpFst}\ \isavar{k}{\isacharparenright}{\kern0pt}{\isacharparenright}{\kern0pt}{\isacharparenright}{\kern0pt}{\isacharsemicolon}{\kern0pt}\ \isaconst{wft}\ \isavar{z}{\isacharsemicolon}{\kern0pt}\ \isaconst{wft}\ \isavar{k}{\isacharsemicolon}{\kern0pt}\ \isaconst{wft}\ \isavar{zA}{\isacharsemicolon}{\kern0pt}\ \isaconst{wft}\ \isavar{zB}{\isacharsemicolon}{\kern0pt}\ \isaconst{wft}\ \isavar{ni}{\isacharsemicolon}{\kern0pt}\ \isaconst{wft}\ \isavar{n}{\isasymrbrakk}\ {\isasymLongrightarrow}\ \isaconst{prf{\isacharunderscore}{\kern0pt}derives{\isachardot}{\kern0pt}entails}\ {\isacharparenleft}{\kern0pt}\isaconst{sri{\isacharunderscore}{\kern0pt}host{\isachardot}{\kern0pt}sri{\isacharunderscore}{\kern0pt}derives}\ \isavar{E}\ \isavar{ar}\ \isavar{ante}\ \isavar{X}\ {\isacharparenleft}{\kern0pt}{\isasymlambda}{\isacharunderscore}{\kern0pt}\ {\isacharunderscore}{\kern0pt}{\isachardot}{\kern0pt}\ {\isacharbrackleft}{\kern0pt}{\isacharbrackright}{\kern0pt}{\isacharparenright}{\kern0pt}{\isacharparenright}{\kern0pt}\ \isavar{{\isasymTheta}}\ {\isacharparenleft}{\kern0pt}\isaconst{c{\isadigit{3}}{\isacharunderscore}{\kern0pt}exG{\isachardot}{\kern0pt}c{\isadigit{3}}Clo}\ \isavar{kU}\ {\isacharparenleft}{\kern0pt}\isaconst{fcQC}\ \isavar{z}\ {\isacharparenleft}{\kern0pt}\isaconst{cmp}\ \isaconst{submPHdIdx}\ \isactrlbold {\isasymcdot}\ \isaconst{cpPair}\ {\isacharparenleft}{\kern0pt}\isactrlbold n{\isasymlbrace}\isactrlbold v\isactrlsub {\isadigit{0}}{\isasymrbrace}{\isacharparenright}{\kern0pt}\ {\isacharparenleft}{\kern0pt}\isactrlbold S\ \isavar{ni}{\isacharparenright}{\kern0pt}\ \isactrlbold {\isasymcdot}\ \isaconst{cpPair}\ \isactrlbold {\isadigit{0}}\ {\isacharparenleft}{\kern0pt}\isaconst{cmp}\ \isaconst{liftPHdIdx}\ \isactrlbold {\isasymcdot}\ {\isacharparenleft}{\kern0pt}\isactrlbold n{\isadigit{1}}{\isacharparenright}{\kern0pt}\ \isactrlbold {\isasymcdot}\ \isaconst{cpPair}\ \isactrlbold {\isadigit{0}}\ {\isacharparenleft}{\kern0pt}\isaconst{cpSnd}\ {\isacharparenleft}{\kern0pt}\isaconst{trmPredR}\ {\isacharparenleft}{\kern0pt}\isaconst{cmp}\ \isaconst{opt{\isacharunderscore}{\kern0pt}hd{\isacharunderscore}{\kern0pt}encIdx}\ \isactrlbold {\isasymcdot}\ \isaconst{lstDrop}\ {\isacharparenleft}{\kern0pt}\isaconst{cpSnd}\ \isavar{k}{\isacharparenright}{\kern0pt}\ \isavar{zB}\ \isactrlbold {\isasymcdot}\ \isaconst{lstDrop}\ {\isacharparenleft}{\kern0pt}\isaconst{cpSnd}\ \isavar{k}{\isacharparenright}{\kern0pt}\ \isavar{zB}{\isacharparenright}{\kern0pt}{\isacharparenright}{\kern0pt}{\isacharparenright}{\kern0pt}{\isacharparenright}{\kern0pt}{\isacharparenright}{\kern0pt}{\isacharparenright}{\kern0pt}\ {\isacharparenleft}{\kern0pt}\isaconst{cpFst}\ {\isacharparenleft}{\kern0pt}\isaconst{trmPredR}\ {\isacharparenleft}{\kern0pt}\isaconst{cpSnd}\ {\isacharparenleft}{\kern0pt}\isaconst{cpSnd}\ {\isacharparenleft}{\kern0pt}\isaconst{cpSnd}\ {\isacharparenleft}{\kern0pt}\isaconst{cpFst}\ {\isacharparenleft}{\kern0pt}\isaconst{trmPredR}\ {\isacharparenleft}{\kern0pt}\isaconst{cpSnd}\ {\isacharparenleft}{\kern0pt}\isaconst{cpSnd}\ {\isacharparenleft}{\kern0pt}\isaconst{cpSnd}\ {\isacharparenleft}{\kern0pt}\isaconst{cmp}\ \isaconst{bsubPIdx}\ \isactrlbold {\isasymcdot}\ {\isacharparenleft}{\kern0pt}\isactrlbold n{\isasymlbrace}\isactrlbold v\isactrlsub {\isadigit{0}}{\isasymrbrace}{\isacharparenright}{\kern0pt}\ \isactrlbold {\isasymcdot}\ \isaconst{cpFst}\ {\isacharparenleft}{\kern0pt}\isaconst{trmPredR}\ {\isacharparenleft}{\kern0pt}\isaconst{cpSnd}\ {\isacharparenleft}{\kern0pt}\isaconst{cpSnd}\ {\isacharparenleft}{\kern0pt}\isaconst{cpSnd}\ {\isacharparenleft}{\kern0pt}\isaconst{cpFst}\ {\isacharparenleft}{\kern0pt}\isaconst{trmPredR}\ {\isacharparenleft}{\kern0pt}\isaconst{cpSnd}\ {\isacharparenleft}{\kern0pt}\isaconst{cpSnd}\ {\isacharparenleft}{\kern0pt}\isaconst{cpSnd}\ {\isacharparenleft}{\kern0pt}\isaconst{cpFst}\ {\isacharparenleft}{\kern0pt}\isaconst{trmPredR}\ {\isacharparenleft}{\kern0pt}\isaconst{cpSnd}\ {\isacharparenleft}{\kern0pt}\isaconst{cpSnd}\ {\isacharparenleft}{\kern0pt}\isaconst{cpSnd}\ {\isacharparenleft}{\kern0pt}\isaconst{cpFst}\ {\isacharparenleft}{\kern0pt}\isaconst{trmPredR}\ {\isacharparenleft}{\kern0pt}\isaconst{cpSnd}\ {\isacharparenleft}{\kern0pt}\isaconst{cpSnd}\ {\isacharparenleft}{\kern0pt}\isaconst{cpSnd}\ {\isacharparenleft}{\kern0pt}\isaconst{cpSnd}\ {\isacharparenleft}{\kern0pt}\isaconst{trmPredR}\ {\isacharparenleft}{\kern0pt}\isaconst{cmp}\ \isaconst{opt{\isacharunderscore}{\kern0pt}hd{\isacharunderscore}{\kern0pt}encIdx}\ \isactrlbold {\isasymcdot}\ \isaconst{lstDrop}\ {\isacharparenleft}{\kern0pt}\isaconst{cpSnd}\ \isavar{k}{\isacharparenright}{\kern0pt}\ \isavar{zA}\ \isactrlbold {\isasymcdot}\ \isaconst{lstDrop}\ {\isacharparenleft}{\kern0pt}\isaconst{cpSnd}\ \isavar{k}{\isacharparenright}{\kern0pt}\ \isavar{zA}{\isacharparenright}{\kern0pt}{\isacharparenright}{\kern0pt}{\isacharparenright}{\kern0pt}{\isacharparenright}{\kern0pt}{\isacharparenright}{\kern0pt}{\isacharparenright}{\kern0pt}{\isacharparenright}{\kern0pt}{\isacharparenright}{\kern0pt}{\isacharparenright}{\kern0pt}{\isacharparenright}{\kern0pt}{\isacharparenright}{\kern0pt}{\isacharparenright}{\kern0pt}{\isacharparenright}{\kern0pt}{\isacharparenright}{\kern0pt}{\isacharparenright}{\kern0pt}{\isacharparenright}{\kern0pt}{\isacharparenright}{\kern0pt}{\isacharparenright}{\kern0pt}{\isacharparenright}{\kern0pt}{\isacharparenright}{\kern0pt}{\isacharparenright}{\kern0pt}{\isacharparenright}{\kern0pt}{\isacharparenright}{\kern0pt}{\isacharparenright}{\kern0pt}{\isacharparenright}{\kern0pt}{\isacharparenright}{\kern0pt}{\isacharparenright}{\kern0pt}{\isacharparenright}{\kern0pt}{\isacharparenright}{\kern0pt}{\isacharparenright}{\kern0pt}{\isacharparenright}{\kern0pt}{\isacharparenright}{\kern0pt}{\isacharparenright}{\kern0pt}\ {\isacharparenleft}{\kern0pt}\isaconst{fcS{\isadigit{0}}L}\ \isavar{z}\ {\isacharparenleft}{\kern0pt}\isaconst{cpFst}\ {\isacharparenleft}{\kern0pt}\isaconst{trmPredR}\ {\isacharparenleft}{\kern0pt}\isaconst{cpSnd}\ {\isacharparenleft}{\kern0pt}\isaconst{cpSnd}\ {\isacharparenleft}{\kern0pt}\isaconst{cpSnd}\ {\isacharparenleft}{\kern0pt}\isaconst{cpFst}\ {\isacharparenleft}{\kern0pt}\isaconst{trmPredR}\ {\isacharparenleft}{\kern0pt}\isaconst{cpSnd}\ {\isacharparenleft}{\kern0pt}\isaconst{cpSnd}\ {\isacharparenleft}{\kern0pt}\isaconst{cpSnd}\ {\isacharparenleft}{\kern0pt}\isaconst{cmp}\ \isaconst{bsubPIdx}\ \isactrlbold {\isasymcdot}\ {\isacharparenleft}{\kern0pt}\isactrlbold n{\isasymlbrace}\isactrlbold v\isactrlsub {\isadigit{0}}{\isasymrbrace}{\isacharparenright}{\kern0pt}\ \isactrlbold {\isasymcdot}\ \isaconst{cpFst}\ {\isacharparenleft}{\kern0pt}\isaconst{trmPredR}\ {\isacharparenleft}{\kern0pt}\isaconst{cpSnd}\ {\isacharparenleft}{\kern0pt}\isaconst{cpSnd}\ {\isacharparenleft}{\kern0pt}\isaconst{cpSnd}\ {\isacharparenleft}{\kern0pt}\isaconst{cpFst}\ {\isacharparenleft}{\kern0pt}\isaconst{trmPredR}\ {\isacharparenleft}{\kern0pt}\isaconst{cpSnd}\ {\isacharparenleft}{\kern0pt}\isaconst{cpSnd}\ {\isacharparenleft}{\kern0pt}\isaconst{cpSnd}\ {\isacharparenleft}{\kern0pt}\isaconst{cpFst}\ {\isacharparenleft}{\kern0pt}\isaconst{trmPredR}\ {\isacharparenleft}{\kern0pt}\isaconst{cpSnd}\ {\isacharparenleft}{\kern0pt}\isaconst{cpSnd}\ {\isacharparenleft}{\kern0pt}\isaconst{cpSnd}\ {\isacharparenleft}{\kern0pt}\isaconst{cpFst}\ {\isacharparenleft}{\kern0pt}\isaconst{trmPredR}\ {\isacharparenleft}{\kern0pt}\isaconst{cpSnd}\ {\isacharparenleft}{\kern0pt}\isaconst{cpSnd}\ {\isacharparenleft}{\kern0pt}\isaconst{cpSnd}\ {\isacharparenleft}{\kern0pt}\isaconst{cpSnd}\ {\isacharparenleft}{\kern0pt}\isaconst{trmPredR}\ {\isacharparenleft}{\kern0pt}\isaconst{cmp}\ \isaconst{opt{\isacharunderscore}{\kern0pt}hd{\isacharunderscore}{\kern0pt}encIdx}\ \isactrlbold {\isasymcdot}\ \isaconst{lstDrop}\ {\isacharparenleft}{\kern0pt}\isaconst{cpSnd}\ \isavar{k}{\isacharparenright}{\kern0pt}\ \isavar{zA}\ \isactrlbold {\isasymcdot}\ \isaconst{lstDrop}\ {\isacharparenleft}{\kern0pt}\isaconst{cpSnd}\ \isavar{k}{\isacharparenright}{\kern0pt}\ \isavar{zA}{\isacharparenright}{\kern0pt}{\isacharparenright}{\kern0pt}{\isacharparenright}{\kern0pt}{\isacharparenright}{\kern0pt}{\isacharparenright}{\kern0pt}{\isacharparenright}{\kern0pt}{\isacharparenright}{\kern0pt}{\isacharparenright}{\kern0pt}{\isacharparenright}{\kern0pt}{\isacharparenright}{\kern0pt}{\isacharparenright}{\kern0pt}{\isacharparenright}{\kern0pt}{\isacharparenright}{\kern0pt}{\isacharparenright}{\kern0pt}{\isacharparenright}{\kern0pt}{\isacharparenright}{\kern0pt}{\isacharparenright}{\kern0pt}{\isacharparenright}{\kern0pt}{\isacharparenright}{\kern0pt}{\isacharparenright}{\kern0pt}{\isacharparenright}{\kern0pt}{\isacharparenright}{\kern0pt}{\isacharparenright}{\kern0pt}{\isacharparenright}{\kern0pt}{\isacharparenright}{\kern0pt}{\isacharparenright}{\kern0pt}{\isacharparenright}{\kern0pt}{\isacharparenright}{\kern0pt}{\isacharparenright}{\kern0pt}{\isacharparenright}{\kern0pt}{\isacharparenright}{\kern0pt}{\isacharparenright}{\kern0pt}{\isacharparenright}{\kern0pt}{\isacharparenright}{\kern0pt}{\isacharparenright}{\kern0pt}}%
}%
\SNIP{SIGA-Paper-Statements:thm:c3-clo-E+1-0}{%
\isakeywordONE{thm}\isamarkupfalse%
\ c{\isadigit{3}}{\isacharunderscore}{\kern0pt}clo{\isacharunderscore}{\kern0pt}E%
\isanewline%
}%
\SNIP{SIGA-Paper-Statements:thm:c3-clo-E+1-1}{%
\isa{{\isasymlbrakk}\isaconst{c{\isadigit{3}}{\isacharunderscore}{\kern0pt}exG}\ \isavar{slt}\ \isavar{sR}\ \isavar{E}\ \isavar{ar}\ \isavar{lv}\ \isavar{ante}\ \isavar{X}\ \isavar{kU}\ \isavar{kH}{\isacharsemicolon}{\kern0pt}\ {\isasymAnd}\isabound{c}{\isachardot}{\kern0pt}\ \isaconst{bsub}\ \isabound{c}\ \isavar{S{\isadigit{0}}L}\ {\isacharequal}{\kern0pt}\ \isavar{S{\isadigit{0}}{\isachardot}{\kern0pt}{\isadigit{0}}}\ \isabound{c}{\isacharsemicolon}{\kern0pt}\ \isaconst{prf{\isacharunderscore}{\kern0pt}derives{\isachardot}{\kern0pt}entails}\ {\isacharparenleft}{\kern0pt}\isaconst{sri{\isacharunderscore}{\kern0pt}host{\isachardot}{\kern0pt}sri{\isacharunderscore}{\kern0pt}derives}\ \isavar{E}\ \isavar{ar}\ \isavar{ante}\ \isavar{X}\ {\isacharparenleft}{\kern0pt}{\isasymlambda}{\isacharunderscore}{\kern0pt}\ {\isacharunderscore}{\kern0pt}{\isachardot}{\kern0pt}\ {\isacharbrackleft}{\kern0pt}{\isacharbrackright}{\kern0pt}{\isacharparenright}{\kern0pt}{\isacharparenright}{\kern0pt}\ \isavar{{\isasymGamma}}\ {\isacharparenleft}{\kern0pt}\isaconst{c{\isadigit{3}}{\isacharunderscore}{\kern0pt}exG{\isachardot}{\kern0pt}c{\isadigit{3}}Clo}\ \isavar{kU}\ \isavar{Q}\ \isavar{PHI}\ \isavar{S{\isadigit{0}}L}{\isacharparenright}{\kern0pt}{\isacharsemicolon}{\kern0pt}\ \isaconst{prf{\isacharunderscore}{\kern0pt}derives{\isachardot}{\kern0pt}entails}\ {\isacharparenleft}{\kern0pt}\isaconst{sri{\isacharunderscore}{\kern0pt}host{\isachardot}{\kern0pt}sri{\isacharunderscore}{\kern0pt}derives}\ \isavar{E}\ \isavar{ar}\ \isavar{ante}\ \isavar{X}\ {\isacharparenleft}{\kern0pt}{\isasymlambda}{\isacharunderscore}{\kern0pt}\ {\isacharunderscore}{\kern0pt}{\isachardot}{\kern0pt}\ {\isacharbrackleft}{\kern0pt}{\isacharbrackright}{\kern0pt}{\isacharparenright}{\kern0pt}{\isacharparenright}{\kern0pt}\ \isavar{{\isasymGamma}}\ {\isacharparenleft}{\kern0pt}\isavar{c}\ \isactrlbold N{\isacharparenright}{\kern0pt}{\isacharsemicolon}{\kern0pt}\ \isaconst{prf{\isacharunderscore}{\kern0pt}derives{\isachardot}{\kern0pt}entails}\ {\isacharparenleft}{\kern0pt}\isaconst{sri{\isacharunderscore}{\kern0pt}host{\isachardot}{\kern0pt}sri{\isacharunderscore}{\kern0pt}derives}\ \isavar{E}\ \isavar{ar}\ \isavar{ante}\ \isavar{X}\ {\isacharparenleft}{\kern0pt}{\isasymlambda}{\isacharunderscore}{\kern0pt}\ {\isacharunderscore}{\kern0pt}{\isachardot}{\kern0pt}\ {\isacharbrackleft}{\kern0pt}{\isacharbrackright}{\kern0pt}{\isacharparenright}{\kern0pt}{\isacharparenright}{\kern0pt}\ \isavar{{\isasymGamma}}\ {\isacharparenleft}{\kern0pt}\isaconst{trV}\ {\isacharparenleft}{\kern0pt}\isaconst{iSubM}\ {\isacharparenleft}{\kern0pt}\isaconst{updSubM}\ {\isacharparenleft}{\kern0pt}\isavar{S{\isadigit{0}}{\isachardot}{\kern0pt}{\isadigit{0}}}\ \isavar{c}{\isacharparenright}{\kern0pt}\ {\isacharparenleft}{\kern0pt}\isactrlbold n\isaconst{Suc}\ {\isadigit{0}}{\isacharparenright}{\kern0pt}\ \isavar{Q}{\isacharparenright}{\kern0pt}\ \isavar{PHI}{\isacharparenright}{\kern0pt}\ {\isacharparenleft}{\kern0pt}\isactrlbold n\isaconst{Suc}\ {\isadigit{0}}{\isacharparenright}{\kern0pt}{\isacharparenright}{\kern0pt}{\isasymrbrakk}\ {\isasymLongrightarrow}\ \isaconst{prf{\isacharunderscore}{\kern0pt}derives{\isachardot}{\kern0pt}entails}\ {\isacharparenleft}{\kern0pt}\isaconst{sri{\isacharunderscore}{\kern0pt}host{\isachardot}{\kern0pt}sri{\isacharunderscore}{\kern0pt}derives}\ \isavar{E}\ \isavar{ar}\ \isavar{ante}\ \isavar{X}\ {\isacharparenleft}{\kern0pt}{\isasymlambda}{\isacharunderscore}{\kern0pt}\ {\isacharunderscore}{\kern0pt}{\isachardot}{\kern0pt}\ {\isacharbrackleft}{\kern0pt}{\isacharbrackright}{\kern0pt}{\isacharparenright}{\kern0pt}{\isacharparenright}{\kern0pt}\ \isavar{{\isasymGamma}}\ {\isacharparenleft}{\kern0pt}\isaconst{trV}\ {\isacharparenleft}{\kern0pt}\isaconst{mkAppS}\ \isavar{Q}\ {\isacharparenleft}{\kern0pt}\isaconst{trNumC}\ \isavar{c}{\isacharparenright}{\kern0pt}{\isacharparenright}{\kern0pt}\ {\isacharparenleft}{\kern0pt}\isactrlbold n\isaconst{Suc}\ {\isadigit{0}}{\isacharparenright}{\kern0pt}{\isacharparenright}{\kern0pt}}%
}%
\SNIP{SIGA-Paper-Statements:thm:c3-gfix-arm+1-0}{%
\isakeywordONE{thm}\isamarkupfalse%
\ c{\isadigit{3}}{\isacharunderscore}{\kern0pt}gfix{\isacharunderscore}{\kern0pt}arm%
\isanewline%
}%
\SNIP{SIGA-Paper-Statements:thm:c3-gfix-arm+1-1}{%
\isa{{\isasymlbrakk}\isaconst{c{\isadigit{3}}{\isacharunderscore}{\kern0pt}exG}\ \isavar{slt}\ \isavar{sR}\ \isavar{E}\ \isavar{ar}\ \isavar{lv}\ \isavar{ante}\ \isavar{X}\ \isavar{kU}\ \isavar{kH}{\isacharsemicolon}{\kern0pt}\ \isaconst{wfcW}\ {\isacharparenleft}{\kern0pt}\isaconst{wftx}\ \isavar{E}{\isacharparenright}{\kern0pt}\ \isavar{{\isasymDelta}}{\isacharsemicolon}{\kern0pt}\ \isaconst{prf{\isacharunderscore}{\kern0pt}derives{\isachardot}{\kern0pt}entails}\ {\isacharparenleft}{\kern0pt}\isaconst{sri{\isacharunderscore}{\kern0pt}host{\isachardot}{\kern0pt}sri{\isacharunderscore}{\kern0pt}derives}\ \isavar{E}\ \isavar{ar}\ \isavar{ante}\ \isavar{X}\ {\isacharparenleft}{\kern0pt}{\isasymlambda}{\isacharunderscore}{\kern0pt}\ {\isacharunderscore}{\kern0pt}{\isachardot}{\kern0pt}\ {\isacharbrackleft}{\kern0pt}{\isacharbrackright}{\kern0pt}{\isacharparenright}{\kern0pt}{\isacharparenright}{\kern0pt}\ \isavar{{\isasymDelta}}\ {\isacharparenleft}{\kern0pt}\isavar{k}\ \isactrlbold N{\isacharparenright}{\kern0pt}{\isacharsemicolon}{\kern0pt}\ \isaconst{prf{\isacharunderscore}{\kern0pt}derives{\isachardot}{\kern0pt}entails}\ {\isacharparenleft}{\kern0pt}\isaconst{sri{\isacharunderscore}{\kern0pt}host{\isachardot}{\kern0pt}sri{\isacharunderscore}{\kern0pt}derives}\ \isavar{E}\ \isavar{ar}\ \isavar{ante}\ \isavar{X}\ {\isacharparenleft}{\kern0pt}{\isasymlambda}{\isacharunderscore}{\kern0pt}\ {\isacharunderscore}{\kern0pt}{\isachardot}{\kern0pt}\ {\isacharbrackleft}{\kern0pt}{\isacharbrackright}{\kern0pt}{\isacharparenright}{\kern0pt}{\isacharparenright}{\kern0pt}\ \isavar{{\isasymDelta}}\ {\isacharparenleft}{\kern0pt}\isaconst{cmp}\ \isaconst{chkGfixIdx}\ \isactrlbold {\isasymcdot}\ \isaconst{cpPair}\ {\isacharparenleft}{\kern0pt}\isaconst{cpSnd}\ \isavar{k}{\isacharparenright}{\kern0pt}\ {\isacharparenleft}{\kern0pt}\isaconst{cpFst}\ {\isacharparenleft}{\kern0pt}\isaconst{cpFst}\ \isavar{k}{\isacharparenright}{\kern0pt}{\isacharparenright}{\kern0pt}\ \isactrlbold {\isasymcdot}\ \isaconst{cpSnd}\ {\isacharparenleft}{\kern0pt}\isaconst{cpFst}\ \isavar{k}{\isacharparenright}{\kern0pt}\ \isactrlbold {\isasymnoteq}\ \isactrlbold {\isadigit{0}}{\isacharparenright}{\kern0pt}{\isacharsemicolon}{\kern0pt}\ \isaconst{prf{\isacharunderscore}{\kern0pt}derives{\isachardot}{\kern0pt}entails}\ {\isacharparenleft}{\kern0pt}\isaconst{sri{\isacharunderscore}{\kern0pt}host{\isachardot}{\kern0pt}sri{\isacharunderscore}{\kern0pt}derives}\ \isavar{E}\ \isavar{ar}\ \isavar{ante}\ \isavar{X}\ {\isacharparenleft}{\kern0pt}{\isasymlambda}{\isacharunderscore}{\kern0pt}\ {\isacharunderscore}{\kern0pt}{\isachardot}{\kern0pt}\ {\isacharbrackleft}{\kern0pt}{\isacharbrackright}{\kern0pt}{\isacharparenright}{\kern0pt}{\isacharparenright}{\kern0pt}\ \isavar{{\isasymDelta}}\ {\isacharparenleft}{\kern0pt}\isaconst{c{\isadigit{3}}{\isacharunderscore}{\kern0pt}exG{\isachardot}{\kern0pt}c{\isadigit{3}}AllT}\ \isavar{kH}\ {\isacharparenleft}{\kern0pt}\isaconst{cpSnd}\ \isavar{k}{\isacharparenright}{\kern0pt}{\isacharparenright}{\kern0pt}{\isacharsemicolon}{\kern0pt}\ \isaconst{prf{\isacharunderscore}{\kern0pt}derives{\isachardot}{\kern0pt}entails}\ {\isacharparenleft}{\kern0pt}\isaconst{sri{\isacharunderscore}{\kern0pt}host{\isachardot}{\kern0pt}sri{\isacharunderscore}{\kern0pt}derives}\ \isavar{E}\ \isavar{ar}\ \isavar{ante}\ \isavar{X}\ {\isacharparenleft}{\kern0pt}{\isasymlambda}{\isacharunderscore}{\kern0pt}\ {\isacharunderscore}{\kern0pt}{\isachardot}{\kern0pt}\ {\isacharbrackleft}{\kern0pt}{\isacharbrackright}{\kern0pt}{\isacharparenright}{\kern0pt}{\isacharparenright}{\kern0pt}\ \isavar{{\isasymDelta}}\ {\isacharparenleft}{\kern0pt}\isaconst{cmp}\ {\isacharparenleft}{\kern0pt}\isaconst{validChkD}\ {\isacharparenleft}{\kern0pt}\isaconst{drvChkIdxG}\ {\isacharparenleft}{\kern0pt}\isaconst{drvChkList}\ {\isacharat}{\kern0pt}\ {\isacharbrackleft}{\kern0pt}\isaconst{chkGfixIdx}{\isacharbrackright}{\kern0pt}{\isacharparenright}{\kern0pt}{\isacharparenright}{\kern0pt}{\isacharparenright}{\kern0pt}\ \isactrlbold {\isasymcdot}\ {\isacharparenleft}{\kern0pt}\isactrlbold S\ \isavar{k}{\isacharparenright}{\kern0pt}\ \isactrlbold {\isasymcdot}\ {\isacharparenleft}{\kern0pt}\isactrlbold S\ \isavar{k}{\isacharparenright}{\kern0pt}\ \isactrlbold {\isacharequal}{\kern0pt}\ \isactrlbold n\isaconst{Suc}\ {\isadigit{0}}{\isacharparenright}{\kern0pt}{\isacharsemicolon}{\kern0pt}\ \isaconst{wft}\ \isavar{k}{\isasymrbrakk}\ {\isasymLongrightarrow}\ \isaconst{prf{\isacharunderscore}{\kern0pt}derives{\isachardot}{\kern0pt}entails}\ {\isacharparenleft}{\kern0pt}\isaconst{sri{\isacharunderscore}{\kern0pt}host{\isachardot}{\kern0pt}sri{\isacharunderscore}{\kern0pt}derives}\ \isavar{E}\ \isavar{ar}\ \isavar{ante}\ \isavar{X}\ {\isacharparenleft}{\kern0pt}{\isasymlambda}{\isacharunderscore}{\kern0pt}\ {\isacharunderscore}{\kern0pt}{\isachardot}{\kern0pt}\ {\isacharbrackleft}{\kern0pt}{\isacharbrackright}{\kern0pt}{\isacharparenright}{\kern0pt}{\isacharparenright}{\kern0pt}\ \isavar{{\isasymDelta}}\ {\isacharparenleft}{\kern0pt}\isaconst{c{\isadigit{3}}{\isacharunderscore}{\kern0pt}exG{\isachardot}{\kern0pt}c{\isadigit{3}}NdG}\ \isavar{kH}\ {\isacharparenleft}{\kern0pt}\isaconst{cpFst}\ \isavar{k}{\isacharparenright}{\kern0pt}\ {\isacharparenleft}{\kern0pt}\isactrlbold S\ \isaconst{cpFst}\ \isavar{k}{\isacharparenright}{\kern0pt}{\isacharparenright}{\kern0pt}}%
}%
\SNIP{SIGA-Paper-Statements:thm:c3-snd-gfix+1-0}{%
\isakeywordONE{thm}\isamarkupfalse%
\ c{\isadigit{3}}{\isacharunderscore}{\kern0pt}snd{\isacharunderscore}{\kern0pt}gfix%
\isanewline%
}%
\SNIP{SIGA-Paper-Statements:thm:c3-snd-gfix+1-1}{%
\isa{\isaconst{c{\isadigit{3}}{\isacharunderscore}{\kern0pt}exG}\ \isavar{slt}\ \isavar{sR}\ \isavar{E}\ \isavar{ar}\ \isavar{lv}\ \isavar{ante}\ \isavar{X}\ \isavar{kU}\ \isavar{kH}\ {\isasymLongrightarrow}\ \isaconst{c{\isadigit{3}}{\isacharunderscore}{\kern0pt}exG{\isachardot}{\kern0pt}c{\isadigit{3}}Snd}\ \isavar{E}\ \isavar{ar}\ \isavar{ante}\ \isavar{X}\ \isavar{kH}\ {\isacharparenleft}{\kern0pt}\isaconst{drvChkIdxG}\ {\isacharparenleft}{\kern0pt}\isaconst{drvChkList}\ {\isacharat}{\kern0pt}\ {\isacharbrackleft}{\kern0pt}\isaconst{chkGfixIdx}{\isacharbrackright}{\kern0pt}{\isacharparenright}{\kern0pt}{\isacharparenright}{\kern0pt}\ \isaconst{chkGfixIdx}}%
}%
\SNIP{SIGA-Paper-Statements:thm:c3-snd-allI+1-0}{%
\isakeywordONE{thm}\isamarkupfalse%
\ c{\isadigit{3}}{\isacharunderscore}{\kern0pt}snd{\isacharunderscore}{\kern0pt}allI%
\isanewline%
}%
\SNIP{SIGA-Paper-Statements:thm:c3-snd-allI+1-1}{%
\isa{{\isasymlbrakk}\isaconst{c{\isadigit{3}}{\isacharunderscore}{\kern0pt}exG}\ \isavar{slt}\ \isavar{sR}\ \isavar{E}\ \isavar{ar}\ \isavar{lv}\ \isavar{ante}\ \isavar{X}\ \isavar{kU}\ \isavar{kH}{\isacharsemicolon}{\kern0pt}\ \isaconst{ndTblWG}\ \isavar{Dt}{\isasymrbrakk}\ {\isasymLongrightarrow}\ \isaconst{c{\isadigit{3}}{\isacharunderscore}{\kern0pt}exG{\isachardot}{\kern0pt}c{\isadigit{3}}Snd}\ \isavar{E}\ \isavar{ar}\ \isavar{ante}\ \isavar{X}\ \isavar{kH}\ \isavar{Dt}\ \isaconst{chkAllIIdx}}%
}%
\SNIP{SIGA-Paper-Statements:thm:c3-natInd-stage+1-0}{%
\isakeywordONE{thm}\isamarkupfalse%
\ c{\isadigit{3}}{\isacharunderscore}{\kern0pt}natInd{\isacharunderscore}{\kern0pt}stage%
\isanewline%
}%
\SNIP{SIGA-Paper-Statements:thm:c3-natInd-stage+1-1}{%
\isa{{\isasymlbrakk}\isaconst{c{\isadigit{3}}{\isacharunderscore}{\kern0pt}exG}\ \isavar{slt}\ \isavar{sR}\ \isavar{E}\ \isavar{ar}\ \isavar{lv}\ \isavar{ante}\ \isavar{X}\ \isavar{kU}\ \isavar{kH}{\isacharsemicolon}{\kern0pt}\ \isaconst{wfcW}\ {\isacharparenleft}{\kern0pt}\isaconst{wftx}\ \isavar{E}{\isacharparenright}{\kern0pt}\ \isavar{{\isasymTheta}}{\isacharsemicolon}{\kern0pt}\ \isaconst{prf{\isacharunderscore}{\kern0pt}derives{\isachardot}{\kern0pt}entails}\ {\isacharparenleft}{\kern0pt}\isaconst{sri{\isacharunderscore}{\kern0pt}host{\isachardot}{\kern0pt}sri{\isacharunderscore}{\kern0pt}derives}\ \isavar{E}\ \isavar{ar}\ \isavar{ante}\ \isavar{X}\ {\isacharparenleft}{\kern0pt}{\isasymlambda}{\isacharunderscore}{\kern0pt}\ {\isacharunderscore}{\kern0pt}{\isachardot}{\kern0pt}\ {\isacharbrackleft}{\kern0pt}{\isacharbrackright}{\kern0pt}{\isacharparenright}{\kern0pt}{\isacharparenright}{\kern0pt}\ \isavar{{\isasymTheta}}\ {\isacharparenleft}{\kern0pt}\isavar{k}\ \isactrlbold N{\isacharparenright}{\kern0pt}{\isacharsemicolon}{\kern0pt}\ \isaconst{prf{\isacharunderscore}{\kern0pt}derives{\isachardot}{\kern0pt}entails}\ {\isacharparenleft}{\kern0pt}\isaconst{sri{\isacharunderscore}{\kern0pt}host{\isachardot}{\kern0pt}sri{\isacharunderscore}{\kern0pt}derives}\ \isavar{E}\ \isavar{ar}\ \isavar{ante}\ \isavar{X}\ {\isacharparenleft}{\kern0pt}{\isasymlambda}{\isacharunderscore}{\kern0pt}\ {\isacharunderscore}{\kern0pt}{\isachardot}{\kern0pt}\ {\isacharbrackleft}{\kern0pt}{\isacharbrackright}{\kern0pt}{\isacharparenright}{\kern0pt}{\isacharparenright}{\kern0pt}\ \isavar{{\isasymTheta}}\ {\isacharparenleft}{\kern0pt}\isaconst{c{\isadigit{3}}{\isacharunderscore}{\kern0pt}exG{\isachardot}{\kern0pt}c{\isadigit{3}}AllT}\ \isavar{kH}\ {\isacharparenleft}{\kern0pt}\isaconst{cpSnd}\ \isavar{k}{\isacharparenright}{\kern0pt}{\isacharparenright}{\kern0pt}{\isacharsemicolon}{\kern0pt}\ \isaconst{prf{\isacharunderscore}{\kern0pt}derives{\isachardot}{\kern0pt}entails}\ {\isacharparenleft}{\kern0pt}\isaconst{sri{\isacharunderscore}{\kern0pt}host{\isachardot}{\kern0pt}sri{\isacharunderscore}{\kern0pt}derives}\ \isavar{E}\ \isavar{ar}\ \isavar{ante}\ \isavar{X}\ {\isacharparenleft}{\kern0pt}{\isasymlambda}{\isacharunderscore}{\kern0pt}\ {\isacharunderscore}{\kern0pt}{\isachardot}{\kern0pt}\ {\isacharbrackleft}{\kern0pt}{\isacharbrackright}{\kern0pt}{\isacharparenright}{\kern0pt}{\isacharparenright}{\kern0pt}\ \isavar{{\isasymTheta}}\ {\isacharparenleft}{\kern0pt}\isavar{z}\ \isactrlbold N{\isacharparenright}{\kern0pt}{\isacharsemicolon}{\kern0pt}\ \isaconst{prf{\isacharunderscore}{\kern0pt}derives{\isachardot}{\kern0pt}entails}\ {\isacharparenleft}{\kern0pt}\isaconst{sri{\isacharunderscore}{\kern0pt}host{\isachardot}{\kern0pt}sri{\isacharunderscore}{\kern0pt}derives}\ \isavar{E}\ \isavar{ar}\ \isavar{ante}\ \isavar{X}\ {\isacharparenleft}{\kern0pt}{\isasymlambda}{\isacharunderscore}{\kern0pt}\ {\isacharunderscore}{\kern0pt}{\isachardot}{\kern0pt}\ {\isacharbrackleft}{\kern0pt}{\isacharbrackright}{\kern0pt}{\isacharparenright}{\kern0pt}{\isacharparenright}{\kern0pt}\ \isavar{{\isasymTheta}}\ {\isacharparenleft}{\kern0pt}\isaconst{fkiGz}\ \isactrlbold {\isasymcdot}\ \isavar{z}{\isacharparenright}{\kern0pt}{\isacharsemicolon}{\kern0pt}\ \isaconst{prf{\isacharunderscore}{\kern0pt}derives{\isachardot}{\kern0pt}entails}\ {\isacharparenleft}{\kern0pt}\isaconst{sri{\isacharunderscore}{\kern0pt}host{\isachardot}{\kern0pt}sri{\isacharunderscore}{\kern0pt}derives}\ \isavar{E}\ \isavar{ar}\ \isavar{ante}\ \isavar{X}\ {\isacharparenleft}{\kern0pt}{\isasymlambda}{\isacharunderscore}{\kern0pt}\ {\isacharunderscore}{\kern0pt}{\isachardot}{\kern0pt}\ {\isacharbrackleft}{\kern0pt}{\isacharbrackright}{\kern0pt}{\isacharparenright}{\kern0pt}{\isacharparenright}{\kern0pt}\ \isavar{{\isasymTheta}}\ {\isacharparenleft}{\kern0pt}\isavar{H}\ \isactrlbold N{\isacharparenright}{\kern0pt}{\isacharsemicolon}{\kern0pt}\ \isaconst{prf{\isacharunderscore}{\kern0pt}derives{\isachardot}{\kern0pt}entails}\ {\isacharparenleft}{\kern0pt}\isaconst{sri{\isacharunderscore}{\kern0pt}host{\isachardot}{\kern0pt}sri{\isacharunderscore}{\kern0pt}derives}\ \isavar{E}\ \isavar{ar}\ \isavar{ante}\ \isavar{X}\ {\isacharparenleft}{\kern0pt}{\isasymlambda}{\isacharunderscore}{\kern0pt}\ {\isacharunderscore}{\kern0pt}{\isachardot}{\kern0pt}\ {\isacharbrackleft}{\kern0pt}{\isacharbrackright}{\kern0pt}{\isacharparenright}{\kern0pt}{\isacharparenright}{\kern0pt}\ \isavar{{\isasymTheta}}\ {\isacharparenleft}{\kern0pt}\isaconst{HypT}\ \isaconst{trmTr}\ \isavar{z}\ \isavar{H}{\isacharparenright}{\kern0pt}{\isacharsemicolon}{\kern0pt}\ \isaconst{prf{\isacharunderscore}{\kern0pt}derives{\isachardot}{\kern0pt}entails}\ {\isacharparenleft}{\kern0pt}\isaconst{sri{\isacharunderscore}{\kern0pt}host{\isachardot}{\kern0pt}sri{\isacharunderscore}{\kern0pt}derives}\ \isavar{E}\ \isavar{ar}\ \isavar{ante}\ \isavar{X}\ {\isacharparenleft}{\kern0pt}{\isasymlambda}{\isacharunderscore}{\kern0pt}\ {\isacharunderscore}{\kern0pt}{\isachardot}{\kern0pt}\ {\isacharbrackleft}{\kern0pt}{\isacharbrackright}{\kern0pt}{\isacharparenright}{\kern0pt}{\isacharparenright}{\kern0pt}\ \isavar{{\isasymTheta}}\ {\isacharparenleft}{\kern0pt}\isavar{ni}\ \isactrlbold N{\isacharparenright}{\kern0pt}{\isacharsemicolon}{\kern0pt}\ \isaconst{prf{\isacharunderscore}{\kern0pt}derives{\isachardot}{\kern0pt}entails}\ {\isacharparenleft}{\kern0pt}\isaconst{sri{\isacharunderscore}{\kern0pt}host{\isachardot}{\kern0pt}sri{\isacharunderscore}{\kern0pt}derives}\ \isavar{E}\ \isavar{ar}\ \isavar{ante}\ \isavar{X}\ {\isacharparenleft}{\kern0pt}{\isasymlambda}{\isacharunderscore}{\kern0pt}\ {\isacharunderscore}{\kern0pt}{\isachardot}{\kern0pt}\ {\isacharbrackleft}{\kern0pt}{\isacharbrackright}{\kern0pt}{\isacharparenright}{\kern0pt}{\isacharparenright}{\kern0pt}\ \isavar{{\isasymTheta}}\ {\isacharparenleft}{\kern0pt}\isavar{nc}\ \isactrlbold N{\isacharparenright}{\kern0pt}{\isacharsemicolon}{\kern0pt}\ \isaconst{prf{\isacharunderscore}{\kern0pt}derives{\isachardot}{\kern0pt}entails}\ {\isacharparenleft}{\kern0pt}\isaconst{sri{\isacharunderscore}{\kern0pt}host{\isachardot}{\kern0pt}sri{\isacharunderscore}{\kern0pt}derives}\ \isavar{E}\ \isavar{ar}\ \isavar{ante}\ \isavar{X}\ {\isacharparenleft}{\kern0pt}{\isasymlambda}{\isacharunderscore}{\kern0pt}\ {\isacharunderscore}{\kern0pt}{\isachardot}{\kern0pt}\ {\isacharbrackleft}{\kern0pt}{\isacharbrackright}{\kern0pt}{\isacharparenright}{\kern0pt}{\isacharparenright}{\kern0pt}\ \isavar{{\isasymTheta}}\ {\isacharparenleft}{\kern0pt}\isaconst{iWft}\ \isavar{nc}\ \isactrlbold {\isasymnoteq}\ \isactrlbold {\isadigit{0}}{\isacharparenright}{\kern0pt}{\isacharsemicolon}{\kern0pt}\ \isaconst{prf{\isacharunderscore}{\kern0pt}derives{\isachardot}{\kern0pt}entails}\ {\isacharparenleft}{\kern0pt}\isaconst{sri{\isacharunderscore}{\kern0pt}host{\isachardot}{\kern0pt}sri{\isacharunderscore}{\kern0pt}derives}\ \isavar{E}\ \isavar{ar}\ \isavar{ante}\ \isavar{X}\ {\isacharparenleft}{\kern0pt}{\isasymlambda}{\isacharunderscore}{\kern0pt}\ {\isacharunderscore}{\kern0pt}{\isachardot}{\kern0pt}\ {\isacharbrackleft}{\kern0pt}{\isacharbrackright}{\kern0pt}{\isacharparenright}{\kern0pt}{\isacharparenright}{\kern0pt}\ \isavar{{\isasymTheta}}\ {\isacharparenleft}{\kern0pt}\isaconst{iAllLt}\ {\isacharparenleft}{\kern0pt}\isaconst{subIdx}\ {\isacharparenleft}{\kern0pt}\isaconst{numIdx}\ {\isacharparenleft}{\kern0pt}\isaconst{Suc}\ {\isadigit{0}}{\isacharparenright}{\kern0pt}{\isacharparenright}{\kern0pt}\ {\isacharparenleft}{\kern0pt}\isaconst{freeTIdx}\ {\isacharparenleft}{\kern0pt}\isaconst{projXIdx}\ {\isacharparenleft}{\kern0pt}\isaconst{prInit}\ \isaconst{rInitL}{\isacharparenright}{\kern0pt}{\isacharparenright}{\kern0pt}\ {\isacharparenleft}{\kern0pt}\isaconst{nthJdgIdx}\ {\isacharparenleft}{\kern0pt}\isaconst{projYIdx}\ {\isacharparenleft}{\kern0pt}\isaconst{prInit}\ \isaconst{rInitL}{\isacharparenright}{\kern0pt}{\isacharparenright}{\kern0pt}\ {\isacharparenleft}{\kern0pt}\isaconst{prInit}\ \isaconst{rInitR}{\isacharparenright}{\kern0pt}{\isacharparenright}{\kern0pt}{\isacharparenright}{\kern0pt}{\isacharparenright}{\kern0pt}\ {\isacharparenleft}{\kern0pt}\isaconst{cpPair}\ \isavar{ni}\ \isavar{H}{\isacharparenright}{\kern0pt}\ {\isacharparenleft}{\kern0pt}\isaconst{cmp}\ \isaconst{length{\isacharunderscore}{\kern0pt}encIdx}\ \isactrlbold {\isasymcdot}\ \isavar{H}\ \isactrlbold {\isasymcdot}\ \isavar{H}{\isacharparenright}{\kern0pt}\ \isactrlbold {\isasymnoteq}\ \isactrlbold {\isadigit{0}}{\isacharparenright}{\kern0pt}{\isacharsemicolon}{\kern0pt}\ \isaconst{prf{\isacharunderscore}{\kern0pt}derives{\isachardot}{\kern0pt}entails}\ {\isacharparenleft}{\kern0pt}\isaconst{sri{\isacharunderscore}{\kern0pt}host{\isachardot}{\kern0pt}sri{\isacharunderscore}{\kern0pt}derives}\ \isavar{E}\ \isavar{ar}\ \isavar{ante}\ \isavar{X}\ {\isacharparenleft}{\kern0pt}{\isasymlambda}{\isacharunderscore}{\kern0pt}\ {\isacharunderscore}{\kern0pt}{\isachardot}{\kern0pt}\ {\isacharbrackleft}{\kern0pt}{\isacharbrackright}{\kern0pt}{\isacharparenright}{\kern0pt}{\isacharparenright}{\kern0pt}\ \isavar{{\isasymTheta}}\ {\isacharparenleft}{\kern0pt}\isaconst{tV}\ \isaconst{trmTr}\ {\isacharparenleft}{\kern0pt}\isaconst{iSubM}\ \isavar{z}\ {\isacharparenleft}{\kern0pt}\isaconst{cmp}\ \isaconst{submPHdIdx}\ \isactrlbold {\isasymcdot}\ \isaconst{cpPair}\ {\isacharparenleft}{\kern0pt}\isactrlbold n{\isasymlbrace}\isactrlbold {\isadigit{0}}{\isasymrbrace}{\isacharparenright}{\kern0pt}\ \isavar{ni}\ \isactrlbold {\isasymcdot}\ \isaconst{cpPair}\ \isactrlbold {\isadigit{0}}\ \isavar{nc}{\isacharparenright}{\kern0pt}{\isacharparenright}{\kern0pt}\ {\isacharparenleft}{\kern0pt}\isactrlbold n\isaconst{Suc}\ {\isadigit{0}}{\isacharparenright}{\kern0pt}{\isacharparenright}{\kern0pt}{\isacharsemicolon}{\kern0pt}\ \isaconst{prf{\isacharunderscore}{\kern0pt}derives{\isachardot}{\kern0pt}entails}\ {\isacharparenleft}{\kern0pt}\isaconst{sri{\isacharunderscore}{\kern0pt}host{\isachardot}{\kern0pt}sri{\isacharunderscore}{\kern0pt}derives}\ \isavar{E}\ \isavar{ar}\ \isavar{ante}\ \isavar{X}\ {\isacharparenleft}{\kern0pt}{\isasymlambda}{\isacharunderscore}{\kern0pt}\ {\isacharunderscore}{\kern0pt}{\isachardot}{\kern0pt}\ {\isacharbrackleft}{\kern0pt}{\isacharbrackright}{\kern0pt}{\isacharparenright}{\kern0pt}{\isacharparenright}{\kern0pt}\ \isavar{{\isasymTheta}}\ {\isacharparenleft}{\kern0pt}\isavar{z{\isadigit{2}}{\isachardot}{\kern0pt}{\isadigit{0}}}\ \isactrlbold N{\isacharparenright}{\kern0pt}{\isacharsemicolon}{\kern0pt}\ \isaconst{prf{\isacharunderscore}{\kern0pt}derives{\isachardot}{\kern0pt}entails}\ {\isacharparenleft}{\kern0pt}\isaconst{sri{\isacharunderscore}{\kern0pt}host{\isachardot}{\kern0pt}sri{\isacharunderscore}{\kern0pt}derives}\ \isavar{E}\ \isavar{ar}\ \isavar{ante}\ \isavar{X}\ {\isacharparenleft}{\kern0pt}{\isasymlambda}{\isacharunderscore}{\kern0pt}\ {\isacharunderscore}{\kern0pt}{\isachardot}{\kern0pt}\ {\isacharbrackleft}{\kern0pt}{\isacharbrackright}{\kern0pt}{\isacharparenright}{\kern0pt}{\isacharparenright}{\kern0pt}\ \isavar{{\isasymTheta}}\ {\isacharparenleft}{\kern0pt}\isaconst{gapSub}\ {\isacharparenleft}{\kern0pt}\isactrlbold S\ \isavar{z{\isadigit{2}}{\isachardot}{\kern0pt}{\isadigit{0}}}{\isacharparenright}{\kern0pt}\ {\isacharparenleft}{\kern0pt}\isaconst{cmp}\ \isaconst{length{\isacharunderscore}{\kern0pt}encIdx}\ \isactrlbold {\isasymcdot}\ \isaconst{cpSnd}\ \isavar{k}\ \isactrlbold {\isasymcdot}\ \isaconst{cpSnd}\ \isavar{k}{\isacharparenright}{\kern0pt}\ \isactrlbold {\isacharequal}{\kern0pt}\ \isactrlbold {\isadigit{0}}{\isacharparenright}{\kern0pt}{\isacharsemicolon}{\kern0pt}\ \isaconst{prf{\isacharunderscore}{\kern0pt}derives{\isachardot}{\kern0pt}entails}\ {\isacharparenleft}{\kern0pt}\isaconst{sri{\isacharunderscore}{\kern0pt}host{\isachardot}{\kern0pt}sri{\isacharunderscore}{\kern0pt}derives}\ \isavar{E}\ \isavar{ar}\ \isavar{ante}\ \isavar{X}\ {\isacharparenleft}{\kern0pt}{\isasymlambda}{\isacharunderscore}{\kern0pt}\ {\isacharunderscore}{\kern0pt}{\isachardot}{\kern0pt}\ {\isacharbrackleft}{\kern0pt}{\isacharbrackright}{\kern0pt}{\isacharparenright}{\kern0pt}{\isacharparenright}{\kern0pt}\ \isavar{{\isasymTheta}}\ {\isacharparenleft}{\kern0pt}\isaconst{cpFst}\ {\isacharparenleft}{\kern0pt}\isaconst{trmPredR}\ {\isacharparenleft}{\kern0pt}\isaconst{cmp}\ \isaconst{opt{\isacharunderscore}{\kern0pt}hd{\isacharunderscore}{\kern0pt}encIdx}\ \isactrlbold {\isasymcdot}\ \isaconst{lstDrop}\ {\isacharparenleft}{\kern0pt}\isaconst{cpSnd}\ \isavar{k}{\isacharparenright}{\kern0pt}\ \isavar{z{\isadigit{2}}{\isachardot}{\kern0pt}{\isadigit{0}}}\ \isactrlbold {\isasymcdot}\ \isaconst{lstDrop}\ {\isacharparenleft}{\kern0pt}\isaconst{cpSnd}\ \isavar{k}{\isacharparenright}{\kern0pt}\ \isavar{z{\isadigit{2}}{\isachardot}{\kern0pt}{\isadigit{0}}}{\isacharparenright}{\kern0pt}{\isacharparenright}{\kern0pt}\ \isactrlbold {\isacharequal}{\kern0pt}\ \isaconst{cmp}\ \isaconst{fsetNormHdIdx}\ \isactrlbold {\isasymcdot}\ {\isacharparenleft}{\kern0pt}\isaconst{cmp}\ \isaconst{consHdIdx}\ \isactrlbold {\isasymcdot}\ {\isacharparenleft}{\kern0pt}\isactrlbold S\ \isaconst{mkEqS}\ {\isacharparenleft}{\kern0pt}\isaconst{cpPair}\ \isactrlbold {\isadigit{0}}\ \isavar{ni}{\isacharparenright}{\kern0pt}\ {\isacharparenleft}{\kern0pt}\isaconst{cpPair}\ \isactrlbold {\isadigit{0}}\ \isavar{ni}{\isacharparenright}{\kern0pt}{\isacharparenright}{\kern0pt}\ \isactrlbold {\isasymcdot}\ {\isacharparenleft}{\kern0pt}\isaconst{cmp}\ \isaconst{fsetNormHdIdx}\ \isactrlbold {\isasymcdot}\ {\isacharparenleft}{\kern0pt}\isaconst{cmp}\ \isaconst{consHdIdx}\ \isactrlbold {\isasymcdot}\ {\isacharparenleft}{\kern0pt}\isactrlbold S\ \isavar{nc}{\isacharparenright}{\kern0pt}\ \isactrlbold {\isasymcdot}\ \isavar{H}{\isacharparenright}{\kern0pt}\ \isactrlbold {\isasymcdot}\ {\isacharparenleft}{\kern0pt}\isaconst{cmp}\ \isaconst{consHdIdx}\ \isactrlbold {\isasymcdot}\ {\isacharparenleft}{\kern0pt}\isactrlbold S\ \isavar{nc}{\isacharparenright}{\kern0pt}\ \isactrlbold {\isasymcdot}\ \isavar{H}{\isacharparenright}{\kern0pt}{\isacharparenright}{\kern0pt}{\isacharparenright}{\kern0pt}\ \isactrlbold {\isasymcdot}\ {\isacharparenleft}{\kern0pt}\isaconst{cmp}\ \isaconst{consHdIdx}\ \isactrlbold {\isasymcdot}\ {\isacharparenleft}{\kern0pt}\isactrlbold S\ \isaconst{mkEqS}\ {\isacharparenleft}{\kern0pt}\isaconst{cpPair}\ \isactrlbold {\isadigit{0}}\ \isavar{ni}{\isacharparenright}{\kern0pt}\ {\isacharparenleft}{\kern0pt}\isaconst{cpPair}\ \isactrlbold {\isadigit{0}}\ \isavar{ni}{\isacharparenright}{\kern0pt}{\isacharparenright}{\kern0pt}\ \isactrlbold {\isasymcdot}\ {\isacharparenleft}{\kern0pt}\isaconst{cmp}\ \isaconst{fsetNormHdIdx}\ \isactrlbold {\isasymcdot}\ {\isacharparenleft}{\kern0pt}\isaconst{cmp}\ \isaconst{consHdIdx}\ \isactrlbold {\isasymcdot}\ {\isacharparenleft}{\kern0pt}\isactrlbold S\ \isavar{nc}{\isacharparenright}{\kern0pt}\ \isactrlbold {\isasymcdot}\ \isavar{H}{\isacharparenright}{\kern0pt}\ \isactrlbold {\isasymcdot}\ {\isacharparenleft}{\kern0pt}\isaconst{cmp}\ \isaconst{consHdIdx}\ \isactrlbold {\isasymcdot}\ {\isacharparenleft}{\kern0pt}\isactrlbold S\ \isavar{nc}{\isacharparenright}{\kern0pt}\ \isactrlbold {\isasymcdot}\ \isavar{H}{\isacharparenright}{\kern0pt}{\isacharparenright}{\kern0pt}{\isacharparenright}{\kern0pt}{\isacharparenright}{\kern0pt}{\isacharsemicolon}{\kern0pt}\ \isaconst{prf{\isacharunderscore}{\kern0pt}derives{\isachardot}{\kern0pt}entails}\ {\isacharparenleft}{\kern0pt}\isaconst{sri{\isacharunderscore}{\kern0pt}host{\isachardot}{\kern0pt}sri{\isacharunderscore}{\kern0pt}derives}\ \isavar{E}\ \isavar{ar}\ \isavar{ante}\ \isavar{X}\ {\isacharparenleft}{\kern0pt}{\isasymlambda}{\isacharunderscore}{\kern0pt}\ {\isacharunderscore}{\kern0pt}{\isachardot}{\kern0pt}\ {\isacharbrackleft}{\kern0pt}{\isacharbrackright}{\kern0pt}{\isacharparenright}{\kern0pt}{\isacharparenright}{\kern0pt}\ \isavar{{\isasymTheta}}\ {\isacharparenleft}{\kern0pt}\isaconst{cpSnd}\ {\isacharparenleft}{\kern0pt}\isaconst{trmPredR}\ {\isacharparenleft}{\kern0pt}\isaconst{cmp}\ \isaconst{opt{\isacharunderscore}{\kern0pt}hd{\isacharunderscore}{\kern0pt}encIdx}\ \isactrlbold {\isasymcdot}\ \isaconst{lstDrop}\ {\isacharparenleft}{\kern0pt}\isaconst{cpSnd}\ \isavar{k}{\isacharparenright}{\kern0pt}\ \isavar{z{\isadigit{2}}{\isachardot}{\kern0pt}{\isadigit{0}}}\ \isactrlbold {\isasymcdot}\ \isaconst{lstDrop}\ {\isacharparenleft}{\kern0pt}\isaconst{cpSnd}\ \isavar{k}{\isacharparenright}{\kern0pt}\ \isavar{z{\isadigit{2}}{\isachardot}{\kern0pt}{\isadigit{0}}}{\isacharparenright}{\kern0pt}{\isacharparenright}{\kern0pt}\ \isactrlbold {\isacharequal}{\kern0pt}\ \isaconst{cmp}\ \isaconst{submPHdIdx}\ \isactrlbold {\isasymcdot}\ \isaconst{cpPair}\ {\isacharparenleft}{\kern0pt}\isaconst{mkSucS}\ {\isacharparenleft}{\kern0pt}\isaconst{cpPair}\ \isactrlbold {\isadigit{0}}\ \isavar{ni}{\isacharparenright}{\kern0pt}{\isacharparenright}{\kern0pt}\ \isavar{ni}\ \isactrlbold {\isasymcdot}\ \isaconst{cpPair}\ \isactrlbold {\isadigit{0}}\ \isavar{nc}{\isacharparenright}{\kern0pt}{\isacharsemicolon}{\kern0pt}\ \isaconst{prf{\isacharunderscore}{\kern0pt}derives{\isachardot}{\kern0pt}entails}\ {\isacharparenleft}{\kern0pt}\isaconst{sri{\isacharunderscore}{\kern0pt}host{\isachardot}{\kern0pt}sri{\isacharunderscore}{\kern0pt}derives}\ \isavar{E}\ \isavar{ar}\ \isavar{ante}\ \isavar{X}\ {\isacharparenleft}{\kern0pt}{\isasymlambda}{\isacharunderscore}{\kern0pt}\ {\isacharunderscore}{\kern0pt}{\isachardot}{\kern0pt}\ {\isacharbrackleft}{\kern0pt}{\isacharbrackright}{\kern0pt}{\isacharparenright}{\kern0pt}{\isacharparenright}{\kern0pt}\ \isavar{{\isasymTheta}}\ {\isacharparenleft}{\kern0pt}\isavar{a}\ \isactrlbold N{\isacharparenright}{\kern0pt}{\isacharsemicolon}{\kern0pt}\ \isaconst{prf{\isacharunderscore}{\kern0pt}derives{\isachardot}{\kern0pt}entails}\ {\isacharparenleft}{\kern0pt}\isaconst{sri{\isacharunderscore}{\kern0pt}host{\isachardot}{\kern0pt}sri{\isacharunderscore}{\kern0pt}derives}\ \isavar{E}\ \isavar{ar}\ \isavar{ante}\ \isavar{X}\ {\isacharparenleft}{\kern0pt}{\isasymlambda}{\isacharunderscore}{\kern0pt}\ {\isacharunderscore}{\kern0pt}{\isachardot}{\kern0pt}\ {\isacharbrackleft}{\kern0pt}{\isacharbrackright}{\kern0pt}{\isacharparenright}{\kern0pt}{\isacharparenright}{\kern0pt}\ \isavar{{\isasymTheta}}\ {\isacharparenleft}{\kern0pt}\isaconst{cmp}\ \isaconst{allClIdx}\ \isactrlbold {\isasymcdot}\ \isavar{z}\ \isactrlbold {\isasymcdot}\ {\isacharparenleft}{\kern0pt}\isactrlbold S\ \isavar{k}{\isacharparenright}{\kern0pt}\ \isactrlbold {\isasymnoteq}\ \isactrlbold {\isadigit{0}}{\isacharparenright}{\kern0pt}{\isacharsemicolon}{\kern0pt}\ \isaconst{prf{\isacharunderscore}{\kern0pt}derives{\isachardot}{\kern0pt}entails}\ {\isacharparenleft}{\kern0pt}\isaconst{sri{\isacharunderscore}{\kern0pt}host{\isachardot}{\kern0pt}sri{\isacharunderscore}{\kern0pt}derives}\ \isavar{E}\ \isavar{ar}\ \isavar{ante}\ \isavar{X}\ {\isacharparenleft}{\kern0pt}{\isasymlambda}{\isacharunderscore}{\kern0pt}\ {\isacharunderscore}{\kern0pt}{\isachardot}{\kern0pt}\ {\isacharbrackleft}{\kern0pt}{\isacharbrackright}{\kern0pt}{\isacharparenright}{\kern0pt}{\isacharparenright}{\kern0pt}\ \isavar{{\isasymTheta}}\ {\isacharparenleft}{\kern0pt}\isaconst{cmp}\ {\isacharparenleft}{\kern0pt}\isaconst{validChkD}\ \isavar{Dt}{\isacharparenright}{\kern0pt}\ \isactrlbold {\isasymcdot}\ {\isacharparenleft}{\kern0pt}\isactrlbold S\ \isavar{k}{\isacharparenright}{\kern0pt}\ \isactrlbold {\isasymcdot}\ {\isacharparenleft}{\kern0pt}\isactrlbold S\ \isavar{k}{\isacharparenright}{\kern0pt}\ \isactrlbold {\isacharequal}{\kern0pt}\ \isactrlbold n\isaconst{Suc}\ {\isadigit{0}}{\isacharparenright}{\kern0pt}{\isacharsemicolon}{\kern0pt}\ \isaconst{wft}\ \isavar{k}{\isacharsemicolon}{\kern0pt}\ \isaconst{wft}\ \isavar{z}{\isacharsemicolon}{\kern0pt}\ \isaconst{wft}\ \isavar{H}{\isacharsemicolon}{\kern0pt}\ \isaconst{wft}\ \isavar{ni}{\isacharsemicolon}{\kern0pt}\ \isaconst{wft}\ \isavar{nc}{\isacharsemicolon}{\kern0pt}\ \isaconst{wft}\ \isavar{z{\isadigit{2}}{\isachardot}{\kern0pt}{\isadigit{0}}}{\isasymrbrakk}\ {\isasymLongrightarrow}\ \isaconst{prf{\isacharunderscore}{\kern0pt}derives{\isachardot}{\kern0pt}entails}\ {\isacharparenleft}{\kern0pt}\isaconst{sri{\isacharunderscore}{\kern0pt}host{\isachardot}{\kern0pt}sri{\isacharunderscore}{\kern0pt}derives}\ \isavar{E}\ \isavar{ar}\ \isavar{ante}\ \isavar{X}\ {\isacharparenleft}{\kern0pt}{\isasymlambda}{\isacharunderscore}{\kern0pt}\ {\isacharunderscore}{\kern0pt}{\isachardot}{\kern0pt}\ {\isacharbrackleft}{\kern0pt}{\isacharbrackright}{\kern0pt}{\isacharparenright}{\kern0pt}{\isacharparenright}{\kern0pt}\ \isavar{{\isasymTheta}}\ {\isacharparenleft}{\kern0pt}\isaconst{tV}\ \isaconst{trmTr}\ {\isacharparenleft}{\kern0pt}\isaconst{iSubM}\ {\isacharparenleft}{\kern0pt}\isaconst{updSubM}\ \isavar{z}\ \isavar{ni}\ {\isacharparenleft}{\kern0pt}\isaconst{trNumC}\ \isavar{a}{\isacharparenright}{\kern0pt}{\isacharparenright}{\kern0pt}\ \isavar{nc}{\isacharparenright}{\kern0pt}\ {\isacharparenleft}{\kern0pt}\isactrlbold n\isaconst{Suc}\ {\isadigit{0}}{\isacharparenright}{\kern0pt}{\isacharparenright}{\kern0pt}}%
}%
\SNIP{SIGA-Paper-Statements:thm:c3-cut-list+1-0}{%
\isakeywordONE{thm}\isamarkupfalse%
\ c{\isadigit{3}}{\isacharunderscore}{\kern0pt}cut{\isacharunderscore}{\kern0pt}list%
\isanewline%
}%
\SNIP{SIGA-Paper-Statements:thm:c3-cut-list+1-1}{%
\isa{{\isasymlbrakk}\isaconst{c{\isadigit{3}}{\isacharunderscore}{\kern0pt}exG}\ \isavar{slt}\ \isavar{sR}\ \isavar{E}\ \isavar{ar}\ \isavar{lv}\ \isavar{ante}\ \isavar{X}\ \isavar{kU}\ \isavar{kH}{\isacharsemicolon}{\kern0pt}\ \isaconst{prf{\isacharunderscore}{\kern0pt}derives{\isachardot}{\kern0pt}entails}\ {\isacharparenleft}{\kern0pt}\isaconst{sri{\isacharunderscore}{\kern0pt}host{\isachardot}{\kern0pt}sri{\isacharunderscore}{\kern0pt}derives}\ \isavar{E}\ \isavar{ar}\ \isavar{ante}\ \isavar{X}\ {\isacharparenleft}{\kern0pt}{\isasymlambda}{\isacharunderscore}{\kern0pt}\ {\isacharunderscore}{\kern0pt}{\isachardot}{\kern0pt}\ {\isacharbrackleft}{\kern0pt}{\isacharbrackright}{\kern0pt}{\isacharparenright}{\kern0pt}{\isacharparenright}{\kern0pt}\ {\isacharparenleft}{\kern0pt}\isaconst{fset{\isacharunderscore}{\kern0pt}of{\isacharunderscore}{\kern0pt}list}\ \isavar{as}\ {\isacharbar}{\kern0pt}{\isasymunion}{\isacharbar}{\kern0pt}\ \isavar{{\isasymGamma}}{\isacharparenright}{\kern0pt}\ \isavar{c}{\isacharsemicolon}{\kern0pt}\ {\isasymAnd}\isabound{a}{\isachardot}{\kern0pt}\ \isabound{a}\ {\isasymin}\ \isaconst{set}\ \isavar{as}\ {\isasymLongrightarrow}\ \isaconst{prf{\isacharunderscore}{\kern0pt}derives{\isachardot}{\kern0pt}entails}\ {\isacharparenleft}{\kern0pt}\isaconst{sri{\isacharunderscore}{\kern0pt}host{\isachardot}{\kern0pt}sri{\isacharunderscore}{\kern0pt}derives}\ \isavar{E}\ \isavar{ar}\ \isavar{ante}\ \isavar{X}\ {\isacharparenleft}{\kern0pt}{\isasymlambda}{\isacharunderscore}{\kern0pt}\ {\isacharunderscore}{\kern0pt}{\isachardot}{\kern0pt}\ {\isacharbrackleft}{\kern0pt}{\isacharbrackright}{\kern0pt}{\isacharparenright}{\kern0pt}{\isacharparenright}{\kern0pt}\ \isavar{{\isasymGamma}}\ \isabound{a}{\isasymrbrakk}\ {\isasymLongrightarrow}\ \isaconst{prf{\isacharunderscore}{\kern0pt}derives{\isachardot}{\kern0pt}entails}\ {\isacharparenleft}{\kern0pt}\isaconst{sri{\isacharunderscore}{\kern0pt}host{\isachardot}{\kern0pt}sri{\isacharunderscore}{\kern0pt}derives}\ \isavar{E}\ \isavar{ar}\ \isavar{ante}\ \isavar{X}\ {\isacharparenleft}{\kern0pt}{\isasymlambda}{\isacharunderscore}{\kern0pt}\ {\isacharunderscore}{\kern0pt}{\isachardot}{\kern0pt}\ {\isacharbrackleft}{\kern0pt}{\isacharbrackright}{\kern0pt}{\isacharparenright}{\kern0pt}{\isacharparenright}{\kern0pt}\ \isavar{{\isasymGamma}}\ \isavar{c}}%
}%
\SNIP{SIGA-Paper-Statements:thm:c3-viaL+1-0}{%
\isakeywordONE{thm}\isamarkupfalse%
\ c{\isadigit{3}}{\isacharunderscore}{\kern0pt}viaL%
\isanewline%
}%
\SNIP{SIGA-Paper-Statements:thm:c3-viaL+1-1}{%
\isa{{\isasymlbrakk}\isaconst{c{\isadigit{3}}{\isacharunderscore}{\kern0pt}exG}\ \isavar{slt}\ \isavar{sR}\ \isavar{E}\ \isavar{ar}\ \isavar{lv}\ \isavar{ante}\ \isavar{X}\ \isavar{kU}\ \isavar{kH}{\isacharsemicolon}{\kern0pt}\ \isaconst{entails}\ {\isacharparenleft}{\kern0pt}\isaconst{fset{\isacharunderscore}{\kern0pt}of{\isacharunderscore}{\kern0pt}list}\ \isavar{as}{\isacharparenright}{\kern0pt}\ \isavar{c}{\isacharsemicolon}{\kern0pt}\ \isaconst{list{\isacharunderscore}{\kern0pt}all}\ {\isacharparenleft}{\kern0pt}\isaconst{prf{\isacharunderscore}{\kern0pt}derives{\isachardot}{\kern0pt}entails}\ {\isacharparenleft}{\kern0pt}\isaconst{sri{\isacharunderscore}{\kern0pt}host{\isachardot}{\kern0pt}sri{\isacharunderscore}{\kern0pt}derives}\ \isavar{E}\ \isavar{ar}\ \isavar{ante}\ \isavar{X}\ {\isacharparenleft}{\kern0pt}{\isasymlambda}{\isacharunderscore}{\kern0pt}\ {\isacharunderscore}{\kern0pt}{\isachardot}{\kern0pt}\ {\isacharbrackleft}{\kern0pt}{\isacharbrackright}{\kern0pt}{\isacharparenright}{\kern0pt}{\isacharparenright}{\kern0pt}\ \isavar{{\isasymGamma}}{\isacharparenright}{\kern0pt}\ \isavar{as}{\isasymrbrakk}\ {\isasymLongrightarrow}\ \isaconst{prf{\isacharunderscore}{\kern0pt}derives{\isachardot}{\kern0pt}entails}\ {\isacharparenleft}{\kern0pt}\isaconst{sri{\isacharunderscore}{\kern0pt}host{\isachardot}{\kern0pt}sri{\isacharunderscore}{\kern0pt}derives}\ \isavar{E}\ \isavar{ar}\ \isavar{ante}\ \isavar{X}\ {\isacharparenleft}{\kern0pt}{\isasymlambda}{\isacharunderscore}{\kern0pt}\ {\isacharunderscore}{\kern0pt}{\isachardot}{\kern0pt}\ {\isacharbrackleft}{\kern0pt}{\isacharbrackright}{\kern0pt}{\isacharparenright}{\kern0pt}{\isacharparenright}{\kern0pt}\ \isavar{{\isasymGamma}}\ \isavar{c}}%
}%
\SNIP{SIGA-Paper-Statements:thm:c3-viaG+1-0}{%
\isakeywordONE{thm}\isamarkupfalse%
\ c{\isadigit{3}}{\isacharunderscore}{\kern0pt}viaG%
\isanewline%
}%
\SNIP{SIGA-Paper-Statements:thm:c3-viaG+1-1}{%
\isa{{\isasymlbrakk}\isaconst{c{\isadigit{3}}{\isacharunderscore}{\kern0pt}exG}\ \isavar{slt}\ \isavar{sR}\ \isavar{E}\ \isavar{ar}\ \isavar{lv}\ \isavar{ante}\ \isavar{X}\ \isavar{kU}\ \isavar{kH}{\isacharsemicolon}{\kern0pt}\ \isaconst{sri{\isacharunderscore}{\kern0pt}host{\isachardot}{\kern0pt}sgv{\isacharunderscore}{\kern0pt}entR}\ \isavar{E}\ \isavar{ar}\ \isavar{ante}\ \isavar{X}\ {\isacharparenleft}{\kern0pt}{\isasymlambda}{\isacharunderscore}{\kern0pt}\ {\isacharunderscore}{\kern0pt}{\isachardot}{\kern0pt}\ {\isacharbrackleft}{\kern0pt}{\isacharbrackright}{\kern0pt}{\isacharparenright}{\kern0pt}\ {\isacharparenleft}{\kern0pt}\isaconst{fset{\isacharunderscore}{\kern0pt}of{\isacharunderscore}{\kern0pt}list}\ \isavar{as}{\isacharparenright}{\kern0pt}\ \isavar{c}{\isacharsemicolon}{\kern0pt}\ {\isasymAnd}\isabound{a}{\isachardot}{\kern0pt}\ \isabound{a}\ {\isasymin}\ \isaconst{set}\ \isavar{as}\ {\isasymLongrightarrow}\ \isaconst{prf{\isacharunderscore}{\kern0pt}derives{\isachardot}{\kern0pt}entails}\ {\isacharparenleft}{\kern0pt}\isaconst{sri{\isacharunderscore}{\kern0pt}host{\isachardot}{\kern0pt}sri{\isacharunderscore}{\kern0pt}derives}\ \isavar{E}\ \isavar{ar}\ \isavar{ante}\ \isavar{X}\ {\isacharparenleft}{\kern0pt}{\isasymlambda}{\isacharunderscore}{\kern0pt}\ {\isacharunderscore}{\kern0pt}{\isachardot}{\kern0pt}\ {\isacharbrackleft}{\kern0pt}{\isacharbrackright}{\kern0pt}{\isacharparenright}{\kern0pt}{\isacharparenright}{\kern0pt}\ \isavar{{\isasymGamma}}\ \isabound{a}{\isasymrbrakk}\ {\isasymLongrightarrow}\ \isaconst{prf{\isacharunderscore}{\kern0pt}derives{\isachardot}{\kern0pt}entails}\ {\isacharparenleft}{\kern0pt}\isaconst{sri{\isacharunderscore}{\kern0pt}host{\isachardot}{\kern0pt}sri{\isacharunderscore}{\kern0pt}derives}\ \isavar{E}\ \isavar{ar}\ \isavar{ante}\ \isavar{X}\ {\isacharparenleft}{\kern0pt}{\isasymlambda}{\isacharunderscore}{\kern0pt}\ {\isacharunderscore}{\kern0pt}{\isachardot}{\kern0pt}\ {\isacharbrackleft}{\kern0pt}{\isacharbrackright}{\kern0pt}{\isacharparenright}{\kern0pt}{\isacharparenright}{\kern0pt}\ \isavar{{\isasymGamma}}\ \isavar{c}}%
}%
\SNIP{SIGA-Paper-Statements:context:c3x-ix+2-0}{%
\isakeywordONE{context}\isamarkupfalse%
\ c{\isadigit{3}}x{\isacharunderscore}{\kern0pt}ix%
}%
\SNIP{SIGA-Paper-Statements:thm:c3x-gfixH-GX+1-0}{%
\isakeywordONE{thm}\isamarkupfalse%
\ c{\isadigit{3}}x{\isacharunderscore}{\kern0pt}gfixH{\isacharunderscore}{\kern0pt}GX%
\isanewline%
}%
\SNIP{SIGA-Paper-Statements:thm:c3x-gfixH-GX+1-1}{%
\isa{\isaconst{c{\isadigit{3}}x{\isacharunderscore}{\kern0pt}ix}\ \isavar{slt}\ \isavar{sR}\ \isavar{E}\ \isavar{ar}\ \isavar{lv}\ \isavar{ante}\ \isavar{Mi}\ \isavar{Ar}\ \isavar{Tm}\ {\isasymLongrightarrow}\ {\isacharparenleft}{\kern0pt}\isaconst{pr{\isadigit{2}}fi}\ {\isacharparenleft}{\kern0pt}\isaconst{chkGfixXIdx}\ {\isacharparenleft}{\kern0pt}\isaconst{miG}\ \isavar{Mi}{\isacharparenright}{\kern0pt}\ \isavar{Ar}\ {\isacharparenleft}{\kern0pt}\isaconst{wftXdIdx}\ {\isacharparenleft}{\kern0pt}\isaconst{miG}\ \isavar{Mi}{\isacharparenright}{\kern0pt}{\isacharparenright}{\kern0pt}{\isacharparenright}{\kern0pt}\ {\isasymlangle}{\isasymlbrace}\isavar{P}{\isasymrbrace}{\isacharcomma}{\kern0pt}{\isasymlbrace}\isavar{{\isasymGamma}}{\isasymrbrace}{\isasymrangle}\ {\isasymlbrace}\isavar{c}{\isasymrbrace}\ {\isasymnoteq}\ {\isadigit{0}}{\isacharparenright}{\kern0pt}\ {\isacharequal}{\kern0pt}\ \isaconst{sri{\isacharunderscore}{\kern0pt}tab{\isachardot}{\kern0pt}sgf{\isacharunderscore}{\kern0pt}gfix}\ \isavar{E}\ \isavar{ar}\ \isavar{P}\ \isavar{{\isasymGamma}}\ \isavar{c}}%
}%
\SNIP{SIGA-Paper-Statements:thm:chkSriIB-correct+1-0}{%
\isakeywordONE{thm}\isamarkupfalse%
\ chkSriIB{\isacharunderscore}{\kern0pt}correct%
\isanewline%
}%
\SNIP{SIGA-Paper-Statements:thm:chkSriIB-correct+1-1}{%
\isa{{\isasymlbrakk}\isaconst{c{\isadigit{3}}x{\isacharunderscore}{\kern0pt}ix}\ \isavar{slt}\ \isavar{sR}\ \isavar{E}\ \isavar{ar}\ \isavar{lv}\ \isavar{ante}\ \isavar{Mi}\ \isavar{Ar}\ \isavar{Tm}{\isacharsemicolon}{\kern0pt}\ \isavar{E}\ {\isasymsubseteq}\ {\isacharbraceleft}{\kern0pt}{\isadigit{1}}{\isadigit{0}}{\isacharcomma}{\kern0pt}\ {\isadigit{1}}{\isadigit{1}}{\isacharbraceright}{\kern0pt}{\isacharsemicolon}{\kern0pt}\ {\isasymAnd}\isabound{k}{\isachardot}{\kern0pt}\ \isabound{k}\ {\isasymin}\ \isavar{E}\ {\isasymLongrightarrow}\ {\isadigit{0}}\ {\isacharless}{\kern0pt}\ \isavar{ar}\ \isabound{k}{\isasymrbrakk}\ {\isasymLongrightarrow}\ \isaconst{pr{\isadigit{2}}fi}\ {\isacharparenleft}{\kern0pt}\isaconst{chkSriIBIdx}\ \isavar{Mi}\ \isavar{Ar}\ \isavar{Tm}\ \isavar{a}{\isacharparenright}{\kern0pt}\ {\isasymlangle}{\isasymlbrace}\isavar{P}{\isasymrbrace}{\isacharcomma}{\kern0pt}{\isasymlbrace}\isavar{{\isasymGamma}}{\isasymrbrace}{\isasymrangle}\ {\isasymlbrace}\isavar{c}{\isasymrbrace}\ {\isacharequal}{\kern0pt}\ {\isasymlbrace}\isaconst{sri{\isacharunderscore}{\kern0pt}tab{\isachardot}{\kern0pt}sri{\isacharunderscore}{\kern0pt}IB}\ \isavar{E}\ \isavar{ar}\ \isavar{ante}\ {\isacharparenleft}{\kern0pt}\isaconst{lvnB}\ \isavar{a}{\isacharparenright}{\kern0pt}\ \isavar{P}\ \isavar{{\isasymGamma}}\ \isavar{c}{\isasymrbrace}}%
}%
\SNIP{SIGA-Paper-Statements:context:gcalc+1-0}{%
\isakeywordONE{context}\isamarkupfalse%
\ gcalc%
}%
\SNIP{SIGA-Paper-Statements:thm:hg2-filter-strip+1-0}{%
\isakeywordONE{thm}\isamarkupfalse%
\ hg{\isadigit{2}}{\isacharunderscore}{\kern0pt}filter{\isacharunderscore}{\kern0pt}strip%
\isanewline%
}%
\SNIP{SIGA-Paper-Statements:thm:hg2-filter-strip+1-1}{%
\isa{\isaconst{gcalc}\ \isavar{ent}\ {\isasymLongrightarrow}\ \isaconst{gcalc{\isacharunderscore}{\kern0pt}strip}\ {\isacharparenleft}{\kern0pt}{\isasymlambda}\isabound{{\isasymGamma}}{\isachardot}{\kern0pt}\ \isavar{ent}\ {\isacharparenleft}{\kern0pt}\isaconst{ffilter}\ \isaconst{wft}\ \isabound{{\isasymGamma}}{\isacharparenright}{\kern0pt}{\isacharparenright}{\kern0pt}}%
}%
\SNIP{SIGA-Paper-Statements:context:g2t+3-0}{%
\isakeywordONE{context}\isamarkupfalse%
\ g{\isadigit{2}}t%
}%
\SNIP{SIGA-Paper-Statements:thm:hg2-syn+1-0}{%
\isakeywordONE{thm}\isamarkupfalse%
\ hg{\isadigit{2}}{\isacharunderscore}{\kern0pt}syn%
\isanewline%
}%
\SNIP{SIGA-Paper-Statements:thm:hg2-syn+1-1}{%
\isa{\isaconst{g{\isadigit{2}}t}\ \isavar{L}\ \isavar{D}\ \isavar{ent}\ {\isasymLongrightarrow}\ \isaconst{g{\isadigit{2}}{\isacharunderscore}{\kern0pt}syn}\ \isavar{ent}\ {\isacharparenleft}{\kern0pt}\isaconst{iChkD}\ {\isacharparenleft}{\kern0pt}\isaconst{drvChkIdxG}\ \isavar{L}{\isacharparenright}{\kern0pt}{\isacharparenright}{\kern0pt}}%
}%
\SNIP{SIGA-Paper-Statements:thm:hg2-acc+1-0}{%
\isakeywordONE{thm}\isamarkupfalse%
\ hg{\isadigit{2}}{\isacharunderscore}{\kern0pt}acc%
\isanewline%
}%
\SNIP{SIGA-Paper-Statements:thm:hg2-acc+1-1}{%
\isa{\isaconst{g{\isadigit{2}}t}\ \isavar{L}\ \isavar{D}\ \isavar{ent}\ {\isasymLongrightarrow}\ \isaconst{g{\isadigit{2}}{\isacharunderscore}{\kern0pt}acc}\ \isavar{ent}\ {\isacharparenleft}{\kern0pt}\isaconst{iChkD}\ {\isacharparenleft}{\kern0pt}\isaconst{drvChkIdxG}\ \isavar{L}{\isacharparenright}{\kern0pt}{\isacharparenright}{\kern0pt}}%
}%
\SNIP{SIGA-Paper-Statements:thm:hg2-ent-axioms+1-0}{%
\isakeywordONE{thm}\isamarkupfalse%
\ hg{\isadigit{2}}{\isacharunderscore}{\kern0pt}ent{\isacharunderscore}{\kern0pt}axioms%
\isanewline%
}%
\SNIP{SIGA-Paper-Statements:thm:hg2-ent-axioms+1-1}{%
\isa{\isaconst{g{\isadigit{2}}t}\ \isavar{L}\ \isavar{D}\ \isavar{ent}\ {\isasymLongrightarrow}\ \isaconst{g{\isadigit{2}}{\isacharunderscore}{\kern0pt}ent{\isacharunderscore}{\kern0pt}axioms}\ \isavar{ent}\ {\isacharparenleft}{\kern0pt}\isaconst{iChkD}\ {\isacharparenleft}{\kern0pt}\isaconst{drvChkIdxG}\ \isavar{L}{\isacharparenright}{\kern0pt}{\isacharparenright}{\kern0pt}}%
}%
\SNIP{SIGA-Paper-Statements:thm:hg2-chk-cut1M+1-0}{%
\isakeywordONE{thm}\isamarkupfalse%
\ hg{\isadigit{2}}{\isacharunderscore}{\kern0pt}chk{\isacharunderscore}{\kern0pt}cut{\isadigit{1}}M%
\isanewline%
}%
\SNIP{SIGA-Paper-Statements:thm:hg2-chk-cut1M+1-1}{%
\isa{{\isasymlbrakk}\isaconst{g{\isadigit{2}}t}\ \isavar{L}\ \isavar{D}\ \isavar{ent}{\isacharsemicolon}{\kern0pt}\ \isaconst{prf{\isacharunderscore}{\kern0pt}derives{\isachardot}{\kern0pt}proves}\ \isavar{D}\ \isavar{Q}\ {\isacharparenleft}{\kern0pt}\isavar{A}\ {\isasymtriangleright}\ {\isasymemptyset}{\isacharparenright}{\kern0pt}\ \isavar{B}{\isacharsemicolon}{\kern0pt}\ \isavar{{\isasymGamma}}\ {\isasymturnstile}\ \isavar{u}\ \isactrlbold N{\isacharsemicolon}{\kern0pt}\ \isavar{{\isasymGamma}}\ {\isasymturnstile}\ \isaconst{iChkD}\ {\isacharparenleft}{\kern0pt}\isaconst{drvChkIdxG}\ \isavar{L}{\isacharparenright}{\kern0pt}\ \isavar{u}\ {\isacharparenleft}{\kern0pt}\isactrlbold n{\isasymlbrace}\isavar{A}{\isasymrbrace}{\isacharparenright}{\kern0pt}{\isasymrbrakk}\ {\isasymLongrightarrow}\ \isavar{{\isasymGamma}}\ {\isasymturnstile}\ \isaconst{iChkD}\ {\isacharparenleft}{\kern0pt}\isaconst{drvChkIdxG}\ \isavar{L}{\isacharparenright}{\kern0pt}\ {\isacharparenleft}{\kern0pt}\isaconst{cut{\isadigit{1}}M}\ \isavar{Q}\ \isavar{B}\ \isactrlbold {\isasymcdot}\ \isavar{u}\ \isactrlbold {\isasymcdot}\ \isavar{u}{\isacharparenright}{\kern0pt}\ {\isacharparenleft}{\kern0pt}\isactrlbold n{\isasymlbrace}\isavar{B}{\isasymrbrace}{\isacharparenright}{\kern0pt}}%
}%
\SNIP{SIGA-Paper-Statements:thm:hg2-chk-d3+1-0}{%
\isakeywordONE{thm}\isamarkupfalse%
\ hg{\isadigit{2}}{\isacharunderscore}{\kern0pt}chk{\isacharunderscore}{\kern0pt}d{\isadigit{3}}%
\isanewline%
}%
\SNIP{SIGA-Paper-Statements:thm:hg2-chk-d3+1-1}{%
\isa{{\isasymlbrakk}\isaconst{g{\isadigit{2}}t}\ \isavar{L}\ \isavar{D}\ \isavar{ent}{\isacharsemicolon}{\kern0pt}\ \isaconst{d{\isadigit{3}}Src}\ \isavar{Sx}\ \isavar{SI}\ \isavar{sc}{\isacharsemicolon}{\kern0pt}\ \isavar{{\isasymGamma}}\ {\isasymturnstile}\ \isavar{v}\ \isactrlbold N{\isacharsemicolon}{\kern0pt}\ \isavar{{\isasymGamma}}\ {\isasymturnstile}\ \isaconst{iChkD}\ {\isacharparenleft}{\kern0pt}\isaconst{drvChkIdxG}\ \isavar{L}{\isacharparenright}{\kern0pt}\ \isavar{v}\ \isavar{Sx}{\isasymrbrakk}\ {\isasymLongrightarrow}\ \isavar{{\isasymGamma}}\ {\isasymturnstile}\ \isaconst{iChkD}\ {\isacharparenleft}{\kern0pt}\isaconst{drvChkIdxG}\ \isavar{L}{\isacharparenright}{\kern0pt}\ {\isacharparenleft}{\kern0pt}\isaconst{d{\isadigit{3}}SigmaAtD}\ {\isacharparenleft}{\kern0pt}\isaconst{drvChkIdxG}\ \isavar{L}{\isacharparenright}{\kern0pt}\ \isavar{Sx}\ \isavar{SI}\ \isavar{sc}\ \isactrlbold {\isasymcdot}\ \isavar{v}{\isacharparenright}{\kern0pt}\ {\isacharparenleft}{\kern0pt}\isactrlbold n{\isasymlbrace}\isactrlbold {\isasymnot}\isactrlbold A\ \isactrlbold {\isasymcdot}\ \isaconst{prvFD}\ {\isacharparenleft}{\kern0pt}\isaconst{drvChkIdxG}\ \isavar{L}{\isacharparenright}{\kern0pt}\ \isavar{Sx}{\isasymrbrace}{\isacharparenright}{\kern0pt}}%
}%
\SNIP{SIGA-Paper-Statements:thm:hg2-chk-goedelE+1-0}{%
\isakeywordONE{thm}\isamarkupfalse%
\ hg{\isadigit{2}}{\isacharunderscore}{\kern0pt}chk{\isacharunderscore}{\kern0pt}goedelE%
\isanewline%
}%
\SNIP{SIGA-Paper-Statements:thm:hg2-chk-goedelE+1-1}{%
\isa{{\isasymlbrakk}\isaconst{g{\isadigit{2}}t}\ \isavar{L}\ \isavar{D}\ \isavar{ent}{\isacharsemicolon}{\kern0pt}\ \isavar{{\isasymGamma}}\ {\isasymturnstile}\ \isavar{u}\ \isactrlbold N{\isacharsemicolon}{\kern0pt}\ \isavar{{\isasymGamma}}\ {\isasymturnstile}\ \isavar{v}\ \isactrlbold N{\isacharsemicolon}{\kern0pt}\ \isavar{{\isasymGamma}}\ {\isasymturnstile}\ \isaconst{iChkD}\ {\isacharparenleft}{\kern0pt}\isaconst{drvChkIdxG}\ \isavar{L}{\isacharparenright}{\kern0pt}\ \isavar{u}\ {\isacharparenleft}{\kern0pt}\isactrlbold n{\isasymlbrace}\isavar{g}{\isasymrbrace}{\isacharparenright}{\kern0pt}{\isacharsemicolon}{\kern0pt}\ \isavar{{\isasymGamma}}\ {\isasymturnstile}\ \isaconst{iChkD}\ {\isacharparenleft}{\kern0pt}\isaconst{drvChkIdxG}\ \isavar{L}{\isacharparenright}{\kern0pt}\ \isavar{v}\ {\isacharparenleft}{\kern0pt}\isactrlbold n{\isasymlbrace}\isactrlbold {\isasymnot}\isavar{g}{\isasymrbrace}{\isacharparenright}{\kern0pt}{\isasymrbrakk}\ {\isasymLongrightarrow}\ \isavar{{\isasymGamma}}\ {\isasymturnstile}\ \isaconst{iChkD}\ {\isacharparenleft}{\kern0pt}\isaconst{drvChkIdxG}\ \isavar{L}{\isacharparenright}{\kern0pt}\ {\isacharparenleft}{\kern0pt}\isaconst{goedelE}\ \isactrlbold {\isasymcdot}\ \isavar{u}\ \isactrlbold {\isasymcdot}\ \isavar{v}{\isacharparenright}{\kern0pt}\ \isaconst{cEq{\isadigit{0}}{\isadigit{1}}}}%
}%
\SNIP{SIGA-Paper-Statements:thm:hg2-chk-proves-sf+1-0}{%
\isakeywordONE{thm}\isamarkupfalse%
\ hg{\isadigit{2}}{\isacharunderscore}{\kern0pt}chk{\isacharunderscore}{\kern0pt}proves{\isacharunderscore}{\kern0pt}sf%
\isanewline%
}%
\SNIP{SIGA-Paper-Statements:thm:hg2-chk-proves-sf+1-1}{%
\isa{{\isasymlbrakk}\isaconst{g{\isadigit{2}}t}\ \isavar{L}\ \isavar{D}\ \isavar{ent}{\isacharsemicolon}{\kern0pt}\ \isaconst{prf{\isacharunderscore}{\kern0pt}derives{\isachardot}{\kern0pt}proves}\ \isavar{D}\ \isavar{P}\ {\isasymemptyset}\ \isavar{c}{\isasymrbrakk}\ {\isasymLongrightarrow}\ \isavar{{\isasymGamma}}\ {\isasymturnstile}\ \isaconst{iChkD}\ {\isacharparenleft}{\kern0pt}\isaconst{drvChkIdxG}\ \isavar{L}{\isacharparenright}{\kern0pt}\ {\isacharparenleft}{\kern0pt}\isactrlbold n{\isasymlbrace}\isavar{P}{\isasymrbrace}{\isacharparenright}{\kern0pt}\ {\isacharparenleft}{\kern0pt}\isactrlbold n{\isasymlbrace}\isavar{c}{\isasymrbrace}{\isacharparenright}{\kern0pt}}%
}%
\SNIP{SIGA-Paper-Statements:thm:hg2-chk-dec+1-0}{%
\isakeywordONE{thm}\isamarkupfalse%
\ hg{\isadigit{2}}{\isacharunderscore}{\kern0pt}chk{\isacharunderscore}{\kern0pt}dec%
\isanewline%
}%
\SNIP{SIGA-Paper-Statements:thm:hg2-chk-dec+1-1}{%
\isa{{\isasymlbrakk}\isaconst{g{\isadigit{2}}t}\ \isavar{L}\ \isavar{D}\ \isavar{ent}{\isacharsemicolon}{\kern0pt}\ \isavar{ent}\ \isavar{{\isasymGamma}}\ {\isacharparenleft}{\kern0pt}\isavar{p}\ \isactrlbold N{\isacharparenright}{\kern0pt}{\isacharsemicolon}{\kern0pt}\ \isavar{ent}\ \isavar{{\isasymGamma}}\ {\isacharparenleft}{\kern0pt}\isavar{c}\ \isactrlbold N{\isacharparenright}{\kern0pt}{\isasymrbrakk}\ {\isasymLongrightarrow}\ \isavar{ent}\ \isavar{{\isasymGamma}}\ {\isacharparenleft}{\kern0pt}\isaconst{iChkD}\ {\isacharparenleft}{\kern0pt}\isaconst{drvChkIdxG}\ \isavar{L}{\isacharparenright}{\kern0pt}\ \isavar{p}\ \isavar{c}\ \isactrlbold B{\isacharparenright}{\kern0pt}}%
}%
\SNIP{SIGA-Paper-Statements:context:g2-con+1-0}{%
\isakeywordONE{context}\isamarkupfalse%
\ g{\isadigit{2}}{\isacharunderscore}{\kern0pt}con%
}%
\SNIP{SIGA-Paper-Statements:thm:goedel2-textbook+1-0}{%
\isakeywordONE{thm}\isamarkupfalse%
\ goedel{\isadigit{2}}{\isacharunderscore}{\kern0pt}textbook%
\isanewline%
}%
\SNIP{SIGA-Paper-Statements:thm:goedel2-textbook+1-1}{%
\isa{\isaconst{g{\isadigit{2}}{\isacharunderscore}{\kern0pt}con}\ \isavar{ent}\ \isavar{chk}\ {\isasymLongrightarrow}\ {\isasymnot}\ \isavar{ent}\ {\isasymemptyset}\ {\isacharparenleft}{\kern0pt}\isaconst{g{\isadigit{2}}{\isacharunderscore}{\kern0pt}syn{\isachardot}{\kern0pt}ConT}\ \isavar{chk}{\isacharparenright}{\kern0pt}}%
}%
\SNIP{SIGA-Paper-Statements:thm:goedel1+1-0}{%
\isakeywordONE{thm}\isamarkupfalse%
\ goedel{\isadigit{1}}%
\isanewline%
}%
\SNIP{SIGA-Paper-Statements:thm:goedel1+1-1}{%
\isa{\isaconst{g{\isadigit{2}}{\isacharunderscore}{\kern0pt}con}\ \isavar{ent}\ \isavar{chk}\ {\isasymLongrightarrow}\ {\isasymnot}\ \isavar{ent}\ {\isasymemptyset}\ {\isacharparenleft}{\kern0pt}\isaconst{g{\isadigit{2}}{\isacharunderscore}{\kern0pt}syn{\isachardot}{\kern0pt}goedelGT}\ \isavar{chk}{\isacharparenright}{\kern0pt}}%
}%
\SNIP{SIGA-Paper-Statements:context:g2-acc+1-0}{%
\isakeywordONE{context}\isamarkupfalse%
\ g{\isadigit{2}}{\isacharunderscore}{\kern0pt}acc%
}%
\SNIP{SIGA-Paper-Statements:thm:goedelGT-refutes+1-0}{%
\isakeywordONE{thm}\isamarkupfalse%
\ goedelGT{\isacharunderscore}{\kern0pt}refutes%
\isanewline%
}%
\SNIP{SIGA-Paper-Statements:thm:goedelGT-refutes+1-1}{%
\isa{{\isasymlbrakk}\isaconst{g{\isadigit{2}}{\isacharunderscore}{\kern0pt}acc}\ \isavar{ent}\ \isavar{chk}{\isacharsemicolon}{\kern0pt}\ \isavar{ent}\ {\isasymemptyset}\ {\isacharparenleft}{\kern0pt}\isaconst{g{\isadigit{2}}{\isacharunderscore}{\kern0pt}syn{\isachardot}{\kern0pt}goedelGT}\ \isavar{chk}{\isacharparenright}{\kern0pt}{\isasymrbrakk}\ {\isasymLongrightarrow}\ \isavar{ent}\ {\isasymemptyset}\ {\isacharparenleft}{\kern0pt}\isactrlbold {\isadigit{0}}\ \isactrlbold {\isacharequal}{\kern0pt}\ \isactrlbold n{\isadigit{1}}{\isacharparenright}{\kern0pt}}%
}%
\SNIP{SIGA-Paper-Statements:context:g2-ent+1-0}{%
\isakeywordONE{context}\isamarkupfalse%
\ g{\isadigit{2}}{\isacharunderscore}{\kern0pt}ent%
}%
\SNIP{SIGA-Paper-Statements:thm:not-goedelGT-not-con-ent+1-0}{%
\isakeywordONE{thm}\isamarkupfalse%
\ not{\isacharunderscore}{\kern0pt}goedelGT{\isacharunderscore}{\kern0pt}not{\isacharunderscore}{\kern0pt}con{\isacharunderscore}{\kern0pt}ent%
\isanewline%
}%
\SNIP{SIGA-Paper-Statements:thm:not-goedelGT-not-con-ent+1-1}{%
\isa{\isaconst{g{\isadigit{2}}{\isacharunderscore}{\kern0pt}ent}\ \isavar{ent}\ \isavar{chk}\ {\isasymLongrightarrow}\ \isavar{ent}\ {\isacharparenleft}{\kern0pt}\isactrlbold {\isasymnot}\isaconst{g{\isadigit{2}}{\isacharunderscore}{\kern0pt}syn{\isachardot}{\kern0pt}goedelGT}\ \isavar{chk}\ {\isasymtriangleright}\ \isavar{{\isasymGamma}}{\isacharparenright}{\kern0pt}\ {\isacharparenleft}{\kern0pt}\isactrlbold {\isasymnot}\isaconst{g{\isadigit{2}}{\isacharunderscore}{\kern0pt}syn{\isachardot}{\kern0pt}ConT}\ \isavar{chk}{\isacharparenright}{\kern0pt}}%
}%
\SNIP{SIGA-Paper-Statements:thm:goedelGT-under-ConT-textbook+1-0}{%
\isakeywordONE{thm}\isamarkupfalse%
\ goedelGT{\isacharunderscore}{\kern0pt}under{\isacharunderscore}{\kern0pt}ConT{\isacharunderscore}{\kern0pt}textbook%
\isanewline%
}%
\SNIP{SIGA-Paper-Statements:thm:goedelGT-under-ConT-textbook+1-1}{%
\isa{\isaconst{g{\isadigit{2}}{\isacharunderscore}{\kern0pt}ent}\ \isavar{ent}\ \isavar{chk}\ {\isasymLongrightarrow}\ \isavar{ent}\ {\isacharparenleft}{\kern0pt}\isaconst{g{\isadigit{2}}{\isacharunderscore}{\kern0pt}syn{\isachardot}{\kern0pt}ConT}\ \isavar{chk}\ {\isasymtriangleright}\ {\isasymemptyset}{\isacharparenright}{\kern0pt}\ {\isacharparenleft}{\kern0pt}\isaconst{g{\isadigit{2}}{\isacharunderscore}{\kern0pt}syn{\isachardot}{\kern0pt}goedelGT}\ \isavar{chk}{\isacharparenright}{\kern0pt}}%
}%
\SNIP{SIGA-Paper-Statements:thm:ent-necT+1-0}{%
\isakeywordONE{thm}\isamarkupfalse%
\ ent{\isacharunderscore}{\kern0pt}necT%
\isanewline%
}%
\SNIP{SIGA-Paper-Statements:thm:ent-necT+1-1}{%
\isa{{\isasymlbrakk}\isaconst{g{\isadigit{2}}{\isacharunderscore}{\kern0pt}ent}\ \isavar{ent}\ \isavar{chk}{\isacharsemicolon}{\kern0pt}\ \isavar{ent}\ {\isacharparenleft}{\kern0pt}\isavar{A}\ {\isasymtriangleright}\ {\isasymemptyset}{\isacharparenright}{\kern0pt}\ \isavar{B}{\isasymrbrakk}\ {\isasymLongrightarrow}\ \isavar{ent}\ {\isacharparenleft}{\kern0pt}\isactrlbold {\isasymnot}\isactrlbold A\ \isactrlbold {\isasymcdot}\ {\isacharparenleft}{\kern0pt}\isactrlbold {\isasymlambda}{\isacharparenleft}{\kern0pt}\isactrlbold {\isasymnot}\isavar{chk}\ \isactrlbold v\isactrlsub {\isadigit{0}}\ {\isacharparenleft}{\kern0pt}{\isasymupharpoonleft}{\isacharparenleft}{\kern0pt}\isactrlbold n{\isasymlbrace}\isavar{A}{\isasymrbrace}{\isacharparenright}{\kern0pt}{\isacharparenright}{\kern0pt}{\isacharparenright}{\kern0pt}{\isacharparenright}{\kern0pt}\ {\isasymtriangleright}\ \isavar{{\isasymGamma}}{\isacharparenright}{\kern0pt}\ {\isacharparenleft}{\kern0pt}\isactrlbold {\isasymnot}\isactrlbold A\ \isactrlbold {\isasymcdot}\ {\isacharparenleft}{\kern0pt}\isactrlbold {\isasymlambda}{\isacharparenleft}{\kern0pt}\isactrlbold {\isasymnot}\isavar{chk}\ \isactrlbold v\isactrlsub {\isadigit{0}}\ {\isacharparenleft}{\kern0pt}{\isasymupharpoonleft}{\isacharparenleft}{\kern0pt}\isactrlbold n{\isasymlbrace}\isavar{B}{\isasymrbrace}{\isacharparenright}{\kern0pt}{\isacharparenright}{\kern0pt}{\isacharparenright}{\kern0pt}{\isacharparenright}{\kern0pt}{\isacharparenright}{\kern0pt}}%
}%
\SNIP{SIGA-Paper-Statements:thm:D3-entT+1-0}{%
\isakeywordONE{thm}\isamarkupfalse%
\ D{\isadigit{3}}{\isacharunderscore}{\kern0pt}entT%
\isanewline%
}%
\SNIP{SIGA-Paper-Statements:thm:D3-entT+1-1}{%
\isa{\isaconst{g{\isadigit{2}}{\isacharunderscore}{\kern0pt}ent}\ \isavar{ent}\ \isavar{chk}\ {\isasymLongrightarrow}\ \isavar{ent}\ {\isacharparenleft}{\kern0pt}\isactrlbold {\isasymnot}\isactrlbold A\ \isactrlbold {\isasymcdot}\ {\isacharparenleft}{\kern0pt}\isactrlbold {\isasymlambda}{\isacharparenleft}{\kern0pt}\isactrlbold {\isasymnot}\isavar{chk}\ \isactrlbold v\isactrlsub {\isadigit{0}}\ {\isacharparenleft}{\kern0pt}{\isasymupharpoonleft}{\isacharparenleft}{\kern0pt}\isactrlbold n{\isasymlbrace}\isavar{{\isasymphi}}{\isasymrbrace}{\isacharparenright}{\kern0pt}{\isacharparenright}{\kern0pt}{\isacharparenright}{\kern0pt}{\isacharparenright}{\kern0pt}\ {\isasymtriangleright}\ \isavar{{\isasymGamma}}{\isacharparenright}{\kern0pt}\ {\isacharparenleft}{\kern0pt}\isactrlbold {\isasymnot}\isactrlbold A\ \isactrlbold {\isasymcdot}\ {\isacharparenleft}{\kern0pt}\isactrlbold {\isasymlambda}{\isacharparenleft}{\kern0pt}\isactrlbold {\isasymnot}\isavar{chk}\ \isactrlbold v\isactrlsub {\isadigit{0}}\ {\isacharparenleft}{\kern0pt}{\isasymupharpoonleft}{\isacharparenleft}{\kern0pt}\isactrlbold n{\isasymlbrace}\isactrlbold {\isasymnot}\isactrlbold A\ \isactrlbold {\isasymcdot}\ {\isacharparenleft}{\kern0pt}\isactrlbold {\isasymlambda}{\isacharparenleft}{\kern0pt}\isactrlbold {\isasymnot}\isavar{chk}\ \isactrlbold v\isactrlsub {\isadigit{0}}\ {\isacharparenleft}{\kern0pt}{\isasymupharpoonleft}{\isacharparenleft}{\kern0pt}\isactrlbold n{\isasymlbrace}\isavar{{\isasymphi}}{\isasymrbrace}{\isacharparenright}{\kern0pt}{\isacharparenright}{\kern0pt}{\isacharparenright}{\kern0pt}{\isacharparenright}{\kern0pt}{\isasymrbrace}{\isacharparenright}{\kern0pt}{\isacharparenright}{\kern0pt}{\isacharparenright}{\kern0pt}{\isacharparenright}{\kern0pt}{\isacharparenright}{\kern0pt}}%
}%
\SNIP{SIGA-Paper-Statements:thm:D3G-entT+1-0}{%
\isakeywordONE{thm}\isamarkupfalse%
\ D{\isadigit{3}}G{\isacharunderscore}{\kern0pt}entT%
\isanewline%
}%
\SNIP{SIGA-Paper-Statements:thm:D3G-entT+1-1}{%
\isa{\isaconst{g{\isadigit{2}}{\isacharunderscore}{\kern0pt}ent}\ \isavar{ent}\ \isavar{chk}\ {\isasymLongrightarrow}\ \isavar{ent}\ {\isacharparenleft}{\kern0pt}\isactrlbold {\isasymnot}\isactrlbold A\ \isactrlbold {\isasymcdot}\ {\isacharparenleft}{\kern0pt}\isactrlbold {\isasymlambda}{\isacharparenleft}{\kern0pt}\isactrlbold {\isasymnot}\isavar{chk}\ \isactrlbold v\isactrlsub {\isadigit{0}}\ {\isacharparenleft}{\kern0pt}{\isasymupharpoonleft}{\isacharparenleft}{\kern0pt}\isactrlbold n{\isasymlbrace}\isaconst{g{\isadigit{2}}{\isacharunderscore}{\kern0pt}syn{\isachardot}{\kern0pt}goedelGT}\ \isavar{chk}{\isasymrbrace}{\isacharparenright}{\kern0pt}{\isacharparenright}{\kern0pt}{\isacharparenright}{\kern0pt}{\isacharparenright}{\kern0pt}\ {\isasymtriangleright}\ \isavar{{\isasymGamma}}{\isacharparenright}{\kern0pt}\ {\isacharparenleft}{\kern0pt}\isactrlbold {\isasymnot}\isactrlbold A\ \isactrlbold {\isasymcdot}\ {\isacharparenleft}{\kern0pt}\isactrlbold {\isasymlambda}{\isacharparenleft}{\kern0pt}\isactrlbold {\isasymnot}\isavar{chk}\ \isactrlbold v\isactrlsub {\isadigit{0}}\ {\isacharparenleft}{\kern0pt}{\isasymupharpoonleft}{\isacharparenleft}{\kern0pt}\isactrlbold n{\isasymlbrace}\isactrlbold {\isasymnot}\isaconst{g{\isadigit{2}}{\isacharunderscore}{\kern0pt}syn{\isachardot}{\kern0pt}goedelGT}\ \isavar{chk}{\isasymrbrace}{\isacharparenright}{\kern0pt}{\isacharparenright}{\kern0pt}{\isacharparenright}{\kern0pt}{\isacharparenright}{\kern0pt}{\isacharparenright}{\kern0pt}}%
}%
\SNIP{SIGA-Paper-Statements:thm:expl-entT+1-0}{%
\isakeywordONE{thm}\isamarkupfalse%
\ expl{\isacharunderscore}{\kern0pt}entT%
\isanewline%
}%
\SNIP{SIGA-Paper-Statements:thm:expl-entT+1-1}{%
\isa{\isaconst{g{\isadigit{2}}{\isacharunderscore}{\kern0pt}ent}\ \isavar{ent}\ \isavar{chk}\ {\isasymLongrightarrow}\ \isavar{ent}\ {\isacharparenleft}{\kern0pt}\isactrlbold {\isasymnot}\isactrlbold A\ \isactrlbold {\isasymcdot}\ {\isacharparenleft}{\kern0pt}\isactrlbold {\isasymlambda}{\isacharparenleft}{\kern0pt}\isactrlbold {\isasymnot}\isavar{chk}\ \isactrlbold v\isactrlsub {\isadigit{0}}\ {\isacharparenleft}{\kern0pt}{\isasymupharpoonleft}{\isacharparenleft}{\kern0pt}\isactrlbold n{\isasymlbrace}\isactrlbold {\isasymnot}\isavar{g}{\isasymrbrace}{\isacharparenright}{\kern0pt}{\isacharparenright}{\kern0pt}{\isacharparenright}{\kern0pt}{\isacharparenright}{\kern0pt}\ {\isasymtriangleright}\ \isactrlbold {\isasymnot}\isactrlbold A\ \isactrlbold {\isasymcdot}\ {\isacharparenleft}{\kern0pt}\isactrlbold {\isasymlambda}{\isacharparenleft}{\kern0pt}\isactrlbold {\isasymnot}\isavar{chk}\ \isactrlbold v\isactrlsub {\isadigit{0}}\ {\isacharparenleft}{\kern0pt}{\isasymupharpoonleft}{\isacharparenleft}{\kern0pt}\isactrlbold n{\isasymlbrace}\isavar{g}{\isasymrbrace}{\isacharparenright}{\kern0pt}{\isacharparenright}{\kern0pt}{\isacharparenright}{\kern0pt}{\isacharparenright}{\kern0pt}\ {\isasymtriangleright}\ \isavar{{\isasymGamma}}{\isacharparenright}{\kern0pt}\ {\isacharparenleft}{\kern0pt}\isactrlbold {\isasymnot}\isactrlbold A\ \isactrlbold {\isasymcdot}\ {\isacharparenleft}{\kern0pt}\isactrlbold {\isasymlambda}{\isacharparenleft}{\kern0pt}\isactrlbold {\isasymnot}\isavar{chk}\ \isactrlbold v\isactrlsub {\isadigit{0}}\ {\isacharparenleft}{\kern0pt}{\isasymupharpoonleft}\isaconst{rga{\isachardot}{\kern0pt}cEq{\isadigit{0}}{\isadigit{1}}}{\isacharparenright}{\kern0pt}{\isacharparenright}{\kern0pt}{\isacharparenright}{\kern0pt}{\isacharparenright}{\kern0pt}}%
}%
\SNIP{SIGA-Paper-Statements:context:g2-syn+1-0}{%
\isakeywordONE{context}\isamarkupfalse%
\ g{\isadigit{2}}{\isacharunderscore}{\kern0pt}syn%
}%
\SNIP{SIGA-Paper-Statements:thm:goedelST-eq+1-0}{%
\isakeywordONE{thm}\isamarkupfalse%
\ goedelST{\isacharunderscore}{\kern0pt}eq%
\isanewline%
}%
\SNIP{SIGA-Paper-Statements:thm:goedelST-eq+1-1}{%
\isa{\isaconst{g{\isadigit{2}}{\isacharunderscore}{\kern0pt}syn}\ \isavar{ent}\ \isavar{chk}\ {\isasymLongrightarrow}\ \isavar{ent}\ {\isasymemptyset}\ {\isacharparenleft}{\kern0pt}\isaconst{g{\isadigit{2}}{\isacharunderscore}{\kern0pt}syn{\isachardot}{\kern0pt}goedelST}\ \isavar{chk}\ \isactrlbold {\isacharequal}{\kern0pt}\ \isactrlbold n{\isasymlbrace}\isaconst{g{\isadigit{2}}{\isacharunderscore}{\kern0pt}syn{\isachardot}{\kern0pt}goedelGT}\ \isavar{chk}{\isasymrbrace}{\isacharparenright}{\kern0pt}}%
}%
\SNIP{SIGA-Paper-Statements:thm:goedelT-diag-ent+1-0}{%
\isakeywordONE{thm}\isamarkupfalse%
\ goedelT{\isacharunderscore}{\kern0pt}diag{\isacharunderscore}{\kern0pt}ent%
\isanewline%
}%
\SNIP{SIGA-Paper-Statements:thm:goedelT-diag-ent+1-1}{%
\isa{\isaconst{g{\isadigit{2}}{\isacharunderscore}{\kern0pt}syn}\ \isavar{ent}\ \isavar{chk}\ {\isasymLongrightarrow}\ \isavar{ent}\ {\isacharparenleft}{\kern0pt}\isaconst{g{\isadigit{2}}{\isacharunderscore}{\kern0pt}syn{\isachardot}{\kern0pt}goedelGT}\ \isavar{chk}\ {\isasymtriangleright}\ {\isasymemptyset}{\isacharparenright}{\kern0pt}\ {\isacharparenleft}{\kern0pt}\isactrlbold {\isasymnot}\isactrlbold {\isasymnot}\isactrlbold A\ \isactrlbold {\isasymcdot}\ {\isacharparenleft}{\kern0pt}\isactrlbold {\isasymlambda}{\isacharparenleft}{\kern0pt}\isactrlbold {\isasymnot}\isavar{chk}\ \isactrlbold v\isactrlsub {\isadigit{0}}\ {\isacharparenleft}{\kern0pt}{\isasymupharpoonleft}{\isacharparenleft}{\kern0pt}\isactrlbold n{\isasymlbrace}\isaconst{g{\isadigit{2}}{\isacharunderscore}{\kern0pt}syn{\isachardot}{\kern0pt}goedelGT}\ \isavar{chk}{\isasymrbrace}{\isacharparenright}{\kern0pt}{\isacharparenright}{\kern0pt}{\isacharparenright}{\kern0pt}{\isacharparenright}{\kern0pt}{\isacharparenright}{\kern0pt}\ {\isasymand}\ \isavar{ent}\ {\isacharparenleft}{\kern0pt}\isactrlbold {\isasymnot}\isactrlbold {\isasymnot}\isactrlbold A\ \isactrlbold {\isasymcdot}\ {\isacharparenleft}{\kern0pt}\isactrlbold {\isasymlambda}{\isacharparenleft}{\kern0pt}\isactrlbold {\isasymnot}\isavar{chk}\ \isactrlbold v\isactrlsub {\isadigit{0}}\ {\isacharparenleft}{\kern0pt}{\isasymupharpoonleft}{\isacharparenleft}{\kern0pt}\isactrlbold n{\isasymlbrace}\isaconst{g{\isadigit{2}}{\isacharunderscore}{\kern0pt}syn{\isachardot}{\kern0pt}goedelGT}\ \isavar{chk}{\isasymrbrace}{\isacharparenright}{\kern0pt}{\isacharparenright}{\kern0pt}{\isacharparenright}{\kern0pt}{\isacharparenright}{\kern0pt}\ {\isasymtriangleright}\ {\isasymemptyset}{\isacharparenright}{\kern0pt}\ {\isacharparenleft}{\kern0pt}\isaconst{g{\isadigit{2}}{\isacharunderscore}{\kern0pt}syn{\isachardot}{\kern0pt}goedelGT}\ \isavar{chk}{\isacharparenright}{\kern0pt}}%
}%
\SNIP{SIGA-Paper-Statements:thm:goedelT-diag-neg-ent+1-0}{%
\isakeywordONE{thm}\isamarkupfalse%
\ goedelT{\isacharunderscore}{\kern0pt}diag{\isacharunderscore}{\kern0pt}neg{\isacharunderscore}{\kern0pt}ent%
\isanewline%
}%
\SNIP{SIGA-Paper-Statements:thm:goedelT-diag-neg-ent+1-1}{%
\isa{\isaconst{g{\isadigit{2}}{\isacharunderscore}{\kern0pt}syn}\ \isavar{ent}\ \isavar{chk}\ {\isasymLongrightarrow}\ \isavar{ent}\ {\isacharparenleft}{\kern0pt}\isactrlbold {\isasymnot}\isaconst{g{\isadigit{2}}{\isacharunderscore}{\kern0pt}syn{\isachardot}{\kern0pt}goedelGT}\ \isavar{chk}\ {\isasymtriangleright}\ \isavar{{\isasymGamma}}{\isacharparenright}{\kern0pt}\ {\isacharparenleft}{\kern0pt}\isactrlbold {\isasymnot}\isactrlbold A\ \isactrlbold {\isasymcdot}\ {\isacharparenleft}{\kern0pt}\isactrlbold {\isasymlambda}{\isacharparenleft}{\kern0pt}\isactrlbold {\isasymnot}\isavar{chk}\ \isactrlbold v\isactrlsub {\isadigit{0}}\ {\isacharparenleft}{\kern0pt}{\isasymupharpoonleft}{\isacharparenleft}{\kern0pt}\isactrlbold n{\isasymlbrace}\isaconst{g{\isadigit{2}}{\isacharunderscore}{\kern0pt}syn{\isachardot}{\kern0pt}goedelGT}\ \isavar{chk}{\isasymrbrace}{\isacharparenright}{\kern0pt}{\isacharparenright}{\kern0pt}{\isacharparenright}{\kern0pt}{\isacharparenright}{\kern0pt}{\isacharparenright}{\kern0pt}\ {\isasymand}\ \isavar{ent}\ {\isacharparenleft}{\kern0pt}\isactrlbold {\isasymnot}\isactrlbold A\ \isactrlbold {\isasymcdot}\ {\isacharparenleft}{\kern0pt}\isactrlbold {\isasymlambda}{\isacharparenleft}{\kern0pt}\isactrlbold {\isasymnot}\isavar{chk}\ \isactrlbold v\isactrlsub {\isadigit{0}}\ {\isacharparenleft}{\kern0pt}{\isasymupharpoonleft}{\isacharparenleft}{\kern0pt}\isactrlbold n{\isasymlbrace}\isaconst{g{\isadigit{2}}{\isacharunderscore}{\kern0pt}syn{\isachardot}{\kern0pt}goedelGT}\ \isavar{chk}{\isasymrbrace}{\isacharparenright}{\kern0pt}{\isacharparenright}{\kern0pt}{\isacharparenright}{\kern0pt}{\isacharparenright}{\kern0pt}\ {\isasymtriangleright}\ \isavar{{\isasymGamma}}{\isacharparenright}{\kern0pt}\ {\isacharparenleft}{\kern0pt}\isactrlbold {\isasymnot}\isaconst{g{\isadigit{2}}{\isacharunderscore}{\kern0pt}syn{\isachardot}{\kern0pt}goedelGT}\ \isavar{chk}{\isacharparenright}{\kern0pt}}%
}%
\SNIP{SIGA-Paper-Statements:thm:iPrcT-dec+1-0}{%
\isakeywordONE{thm}\isamarkupfalse%
\ iPrcT{\isacharunderscore}{\kern0pt}dec%
\isanewline%
}%
\SNIP{SIGA-Paper-Statements:thm:iPrcT-dec+1-1}{%
\isa{{\isasymlbrakk}\isaconst{g{\isadigit{2}}{\isacharunderscore}{\kern0pt}syn}\ \isavar{ent}\ \isavar{chk}{\isacharsemicolon}{\kern0pt}\ \isavar{ent}\ \isavar{{\isasymGamma}}\ {\isacharparenleft}{\kern0pt}\isavar{c}\ \isactrlbold N{\isacharparenright}{\kern0pt}{\isasymrbrakk}\ {\isasymLongrightarrow}\ \isavar{ent}\ {\isacharparenleft}{\kern0pt}\isactrlbold v\isactrlsub {\isadigit{0}}\ \isactrlbold N\ {\isasymtriangleright}\ {\isasymupharpoonleft}\isavar{{\isasymGamma}}{\isacharparenright}{\kern0pt}\ {\isacharparenleft}{\kern0pt}\isavar{chk}\ \isactrlbold v\isactrlsub {\isadigit{0}}\ {\isacharparenleft}{\kern0pt}{\isasymupharpoonleft}\isavar{c}{\isacharparenright}{\kern0pt}\ \isactrlbold B{\isacharparenright}{\kern0pt}}%
}%
\SNIP{SIGA-Paper-Statements:thm:iPrcT-transfer+1-0}{%
\isakeywordONE{thm}\isamarkupfalse%
\ iPrcT{\isacharunderscore}{\kern0pt}transfer%
\isanewline%
}%
\SNIP{SIGA-Paper-Statements:thm:iPrcT-transfer+1-1}{%
\isa{{\isasymlbrakk}\isaconst{g{\isadigit{2}}{\isacharunderscore}{\kern0pt}syn}\ \isavar{ent}\ \isavar{chk}{\isacharsemicolon}{\kern0pt}\ \isaconst{Syntax{\isacharunderscore}{\kern0pt}Term{\isachardot}{\kern0pt}closed}\ \isavar{a}{\isacharsemicolon}{\kern0pt}\ \isaconst{Syntax{\isacharunderscore}{\kern0pt}Term{\isachardot}{\kern0pt}closed}\ \isavar{b}{\isacharsemicolon}{\kern0pt}\ \isaconst{wft}\ \isavar{a}{\isacharsemicolon}{\kern0pt}\ {\isasymAnd}\isabound{{\isasymDelta}}\ \isabound{v}{\isachardot}{\kern0pt}\ {\isasymlbrakk}\isavar{ent}\ \isabound{{\isasymDelta}}\ {\isacharparenleft}{\kern0pt}\isabound{v}\ \isactrlbold N{\isacharparenright}{\kern0pt}{\isacharsemicolon}{\kern0pt}\ \isavar{ent}\ \isabound{{\isasymDelta}}\ {\isacharparenleft}{\kern0pt}\isavar{chk}\ \isabound{v}\ \isavar{a}{\isacharparenright}{\kern0pt}{\isasymrbrakk}\ {\isasymLongrightarrow}\ \isavar{ent}\ \isabound{{\isasymDelta}}\ {\isacharparenleft}{\kern0pt}\isavar{T}\ \isabound{v}\ \isactrlbold N{\isacharparenright}{\kern0pt}\ {\isasymand}\ \isavar{ent}\ \isabound{{\isasymDelta}}\ {\isacharparenleft}{\kern0pt}\isavar{chk}\ {\isacharparenleft}{\kern0pt}\isavar{T}\ \isabound{v}{\isacharparenright}{\kern0pt}\ \isavar{b}{\isacharparenright}{\kern0pt}{\isasymrbrakk}\ {\isasymLongrightarrow}\ \isavar{ent}\ {\isacharparenleft}{\kern0pt}\isactrlbold {\isasymnot}\isactrlbold A\ \isactrlbold {\isasymcdot}\ {\isacharparenleft}{\kern0pt}\isactrlbold {\isasymlambda}{\isacharparenleft}{\kern0pt}\isactrlbold {\isasymnot}\isavar{chk}\ \isactrlbold v\isactrlsub {\isadigit{0}}\ {\isacharparenleft}{\kern0pt}{\isasymupharpoonleft}\isavar{a}{\isacharparenright}{\kern0pt}{\isacharparenright}{\kern0pt}{\isacharparenright}{\kern0pt}\ {\isasymtriangleright}\ \isavar{{\isasymGamma}}{\isacharparenright}{\kern0pt}\ {\isacharparenleft}{\kern0pt}\isactrlbold {\isasymnot}\isactrlbold A\ \isactrlbold {\isasymcdot}\ {\isacharparenleft}{\kern0pt}\isactrlbold {\isasymlambda}{\isacharparenleft}{\kern0pt}\isactrlbold {\isasymnot}\isavar{chk}\ \isactrlbold v\isactrlsub {\isadigit{0}}\ {\isacharparenleft}{\kern0pt}{\isasymupharpoonleft}\isavar{b}{\isacharparenright}{\kern0pt}{\isacharparenright}{\kern0pt}{\isacharparenright}{\kern0pt}{\isacharparenright}{\kern0pt}}%
}%
\SNIP{SIGA-Paper-Statements:thm:iPrcT-transfer2+1-0}{%
\isakeywordONE{thm}\isamarkupfalse%
\ iPrcT{\isacharunderscore}{\kern0pt}transfer{\isadigit{2}}%
\isanewline%
}%
\SNIP{SIGA-Paper-Statements:thm:iPrcT-transfer2+1-1}{%
\isa{{\isasymlbrakk}\isaconst{g{\isadigit{2}}{\isacharunderscore}{\kern0pt}syn}\ \isavar{ent}\ \isavar{chk}{\isacharsemicolon}{\kern0pt}\ \isaconst{Syntax{\isacharunderscore}{\kern0pt}Term{\isachardot}{\kern0pt}closed}\ \isavar{a}{\isacharsemicolon}{\kern0pt}\ \isaconst{Syntax{\isacharunderscore}{\kern0pt}Term{\isachardot}{\kern0pt}closed}\ \isavar{b}{\isacharsemicolon}{\kern0pt}\ \isaconst{Syntax{\isacharunderscore}{\kern0pt}Term{\isachardot}{\kern0pt}closed}\ \isavar{c}{\isacharsemicolon}{\kern0pt}\ \isaconst{wft}\ \isavar{a}{\isacharsemicolon}{\kern0pt}\ \isaconst{wft}\ \isavar{b}{\isacharsemicolon}{\kern0pt}\ {\isasymAnd}\isabound{{\isasymDelta}}\ \isabound{u}\ \isabound{v}{\isachardot}{\kern0pt}\ {\isasymlbrakk}\isavar{ent}\ \isabound{{\isasymDelta}}\ {\isacharparenleft}{\kern0pt}\isabound{u}\ \isactrlbold N{\isacharparenright}{\kern0pt}{\isacharsemicolon}{\kern0pt}\ \isavar{ent}\ \isabound{{\isasymDelta}}\ {\isacharparenleft}{\kern0pt}\isabound{v}\ \isactrlbold N{\isacharparenright}{\kern0pt}{\isacharsemicolon}{\kern0pt}\ \isavar{ent}\ \isabound{{\isasymDelta}}\ {\isacharparenleft}{\kern0pt}\isavar{chk}\ \isabound{u}\ \isavar{a}{\isacharparenright}{\kern0pt}{\isacharsemicolon}{\kern0pt}\ \isavar{ent}\ \isabound{{\isasymDelta}}\ {\isacharparenleft}{\kern0pt}\isavar{chk}\ \isabound{v}\ \isavar{b}{\isacharparenright}{\kern0pt}{\isasymrbrakk}\ {\isasymLongrightarrow}\ \isavar{ent}\ \isabound{{\isasymDelta}}\ {\isacharparenleft}{\kern0pt}\isavar{T}\ \isabound{u}\ \isabound{v}\ \isactrlbold N{\isacharparenright}{\kern0pt}\ {\isasymand}\ \isavar{ent}\ \isabound{{\isasymDelta}}\ {\isacharparenleft}{\kern0pt}\isavar{chk}\ {\isacharparenleft}{\kern0pt}\isavar{T}\ \isabound{u}\ \isabound{v}{\isacharparenright}{\kern0pt}\ \isavar{c}{\isacharparenright}{\kern0pt}{\isasymrbrakk}\ {\isasymLongrightarrow}\ \isavar{ent}\ {\isacharparenleft}{\kern0pt}\isactrlbold {\isasymnot}\isactrlbold A\ \isactrlbold {\isasymcdot}\ {\isacharparenleft}{\kern0pt}\isactrlbold {\isasymlambda}{\isacharparenleft}{\kern0pt}\isactrlbold {\isasymnot}\isavar{chk}\ \isactrlbold v\isactrlsub {\isadigit{0}}\ {\isacharparenleft}{\kern0pt}{\isasymupharpoonleft}\isavar{b}{\isacharparenright}{\kern0pt}{\isacharparenright}{\kern0pt}{\isacharparenright}{\kern0pt}\ {\isasymtriangleright}\ \isactrlbold {\isasymnot}\isactrlbold A\ \isactrlbold {\isasymcdot}\ {\isacharparenleft}{\kern0pt}\isactrlbold {\isasymlambda}{\isacharparenleft}{\kern0pt}\isactrlbold {\isasymnot}\isavar{chk}\ \isactrlbold v\isactrlsub {\isadigit{0}}\ {\isacharparenleft}{\kern0pt}{\isasymupharpoonleft}\isavar{a}{\isacharparenright}{\kern0pt}{\isacharparenright}{\kern0pt}{\isacharparenright}{\kern0pt}\ {\isasymtriangleright}\ \isavar{{\isasymGamma}}{\isacharparenright}{\kern0pt}\ {\isacharparenleft}{\kern0pt}\isactrlbold {\isasymnot}\isactrlbold A\ \isactrlbold {\isasymcdot}\ {\isacharparenleft}{\kern0pt}\isactrlbold {\isasymlambda}{\isacharparenleft}{\kern0pt}\isactrlbold {\isasymnot}\isavar{chk}\ \isactrlbold v\isactrlsub {\isadigit{0}}\ {\isacharparenleft}{\kern0pt}{\isasymupharpoonleft}\isavar{c}{\isacharparenright}{\kern0pt}{\isacharparenright}{\kern0pt}{\isacharparenright}{\kern0pt}{\isacharparenright}{\kern0pt}}%
}%
\SNIP{SIGA-Paper-Statements:thm:ConT-def+1-0}{%
\isakeywordONE{thm}\isamarkupfalse%
\ ConT{\isacharunderscore}{\kern0pt}def%
\isanewline%
}%
\SNIP{SIGA-Paper-Statements:thm:ConT-def+1-1}{%
\isa{\isaconst{g{\isadigit{2}}{\isacharunderscore}{\kern0pt}syn}\ \isavar{ent}\ \isavar{chk}\ {\isasymLongrightarrow}\ \isaconst{g{\isadigit{2}}{\isacharunderscore}{\kern0pt}syn{\isachardot}{\kern0pt}ConT}\ \isavar{chk}\ {\isasymequiv}\ \isactrlbold A\ \isactrlbold {\isasymcdot}\ {\isacharparenleft}{\kern0pt}\isactrlbold {\isasymlambda}{\isacharparenleft}{\kern0pt}\isactrlbold {\isasymnot}\isavar{chk}\ \isactrlbold v\isactrlsub {\isadigit{0}}\ \isaconst{rga{\isachardot}{\kern0pt}cEq{\isadigit{0}}{\isadigit{1}}}{\isacharparenright}{\kern0pt}{\isacharparenright}{\kern0pt}}%
}%
\SNIP{SIGA-Paper-Statements:context:gcalc-sig-strip+1-0}{%
\isakeywordONE{context}\isamarkupfalse%
\ gcalc{\isacharunderscore}{\kern0pt}sig{\isacharunderscore}{\kern0pt}strip%
}%
\SNIP{SIGA-Paper-Statements:thm:sigma-contrapos+1-0}{%
\isakeywordONE{thm}\isamarkupfalse%
\ sigma{\isacharunderscore}{\kern0pt}contrapos%
\isanewline%
}%
\SNIP{SIGA-Paper-Statements:thm:sigma-contrapos+1-1}{%
\isa{{\isasymlbrakk}\isaconst{gcalc{\isacharunderscore}{\kern0pt}sig{\isacharunderscore}{\kern0pt}strip}\ \isavar{W}\ \isavar{HS}\ \isavar{ent}{\isacharsemicolon}{\kern0pt}\ \isavar{ent}\ {\isacharparenleft}{\kern0pt}\isactrlbold v\isactrlsub {\isadigit{0}}\ \isactrlbold N\ {\isasymtriangleright}\ {\isasymupharpoonleft}\isavar{{\isasymGamma}}{\isacharparenright}{\kern0pt}\ {\isacharparenleft}{\kern0pt}\isavar{D}\ \isactrlbold B{\isacharparenright}{\kern0pt}{\isacharsemicolon}{\kern0pt}\ \isavar{ent}\ {\isacharparenleft}{\kern0pt}\isactrlbold {\isasymnot}\isactrlbold A\ \isactrlbold {\isasymcdot}\ {\isacharparenleft}{\kern0pt}\isactrlbold {\isasymlambda}{\isacharparenleft}{\kern0pt}\isactrlbold {\isasymnot}\isavar{D}{\isacharparenright}{\kern0pt}{\isacharparenright}{\kern0pt}\ {\isasymtriangleright}\ \isavar{{\isasymGamma}}{\isacharparenright}{\kern0pt}\ \isavar{B}{\isasymrbrakk}\ {\isasymLongrightarrow}\ \isavar{ent}\ {\isacharparenleft}{\kern0pt}\isactrlbold {\isasymnot}\isavar{B}\ {\isasymtriangleright}\ \isavar{{\isasymGamma}}{\isacharparenright}{\kern0pt}\ {\isacharparenleft}{\kern0pt}\isactrlbold {\isasymnot}\isactrlbold {\isasymnot}\isactrlbold A\ \isactrlbold {\isasymcdot}\ {\isacharparenleft}{\kern0pt}\isactrlbold {\isasymlambda}{\isacharparenleft}{\kern0pt}\isactrlbold {\isasymnot}\isavar{D}{\isacharparenright}{\kern0pt}{\isacharparenright}{\kern0pt}{\isacharparenright}{\kern0pt}}%
}%
\SNIP{SIGA-Paper-Statements:context:c3x-cnvG+2-0}{%
\isakeywordONE{context}\isamarkupfalse%
\ c{\isadigit{3}}x{\isacharunderscore}{\kern0pt}cnvG%
}%
\SNIP{SIGA-Paper-Statements:thm:cvg-motive+1-0}{%
\isakeywordONE{thm}\isamarkupfalse%
\ cvg{\isacharunderscore}{\kern0pt}motive%
\isanewline%
}%
\SNIP{SIGA-Paper-Statements:thm:cvg-motive+1-1}{%
\isa{{\isasymlbrakk}\isaconst{c{\isadigit{3}}x{\isacharunderscore}{\kern0pt}cnvG}\ \isavar{slt}\ \isavar{sR}\ \isavar{E}\ \isavar{ar}\ \isavar{lv}\ \isavar{ante}\ \isavar{bnd}\ \isavar{PhiL}\ \isavar{spsL}\ \isavar{PhiH}\ \isavar{spsH}\ \isavar{G}\ \isavar{X}{\isacharsemicolon}{\kern0pt}\ \isaconst{prf{\isacharunderscore}{\kern0pt}derives{\isachardot}{\kern0pt}entails}\ {\isacharparenleft}{\kern0pt}\isaconst{sri{\isacharunderscore}{\kern0pt}host{\isachardot}{\kern0pt}sri{\isacharunderscore}{\kern0pt}derives}\ \isavar{E}\ \isavar{ar}\ \isavar{ante}\ {\isacharparenleft}{\kern0pt}\isaconst{sri{\isacharunderscore}{\kern0pt}tab{\isachardot}{\kern0pt}sgf{\isacharunderscore}{\kern0pt}gfix}\ \isavar{E}\ \isavar{ar}{\isacharparenright}{\kern0pt}\ \isavar{bnd}{\isacharparenright}{\kern0pt}\ \isavar{{\isasymGamma}}\ {\isacharparenleft}{\kern0pt}\isaconst{trmGfix}\ \isavar{PhiH}\ \isactrlbold {\isasymcdot}\ \isavar{j}{\isacharparenright}{\kern0pt}{\isacharsemicolon}{\kern0pt}\ \isaconst{prf{\isacharunderscore}{\kern0pt}derives{\isachardot}{\kern0pt}entails}\ {\isacharparenleft}{\kern0pt}\isaconst{sri{\isacharunderscore}{\kern0pt}host{\isachardot}{\kern0pt}sri{\isacharunderscore}{\kern0pt}derives}\ \isavar{E}\ \isavar{ar}\ \isavar{ante}\ {\isacharparenleft}{\kern0pt}\isaconst{sri{\isacharunderscore}{\kern0pt}tab{\isachardot}{\kern0pt}sgf{\isacharunderscore}{\kern0pt}gfix}\ \isavar{E}\ \isavar{ar}{\isacharparenright}{\kern0pt}\ \isavar{bnd}{\isacharparenright}{\kern0pt}\ \isavar{{\isasymGamma}}\ {\isacharparenleft}{\kern0pt}\isavar{j}\ \isactrlbold N{\isacharparenright}{\kern0pt}{\isacharsemicolon}{\kern0pt}\ \isaconst{wft}\ \isavar{j}{\isasymrbrakk}\ {\isasymLongrightarrow}\ \isaconst{prf{\isacharunderscore}{\kern0pt}derives{\isachardot}{\kern0pt}entails}\ {\isacharparenleft}{\kern0pt}\isaconst{sri{\isacharunderscore}{\kern0pt}host{\isachardot}{\kern0pt}sri{\isacharunderscore}{\kern0pt}derives}\ \isavar{E}\ \isavar{ar}\ \isavar{ante}\ {\isacharparenleft}{\kern0pt}\isaconst{sri{\isacharunderscore}{\kern0pt}tab{\isachardot}{\kern0pt}sgf{\isacharunderscore}{\kern0pt}gfix}\ \isavar{E}\ \isavar{ar}{\isacharparenright}{\kern0pt}\ \isavar{bnd}{\isacharparenright}{\kern0pt}\ \isavar{{\isasymGamma}}\ {\isacharparenleft}{\kern0pt}\isaconst{bsub}\ \isavar{j}\ {\isacharparenleft}{\kern0pt}\isaconst{c{\isadigit{3}}x{\isacharunderscore}{\kern0pt}cnvG{\isachardot}{\kern0pt}cvgM}\ \isavar{PhiL}\ \isavar{spsL}\ \isavar{G}{\isacharparenright}{\kern0pt}{\isacharparenright}{\kern0pt}}%
}%
\SNIP{SIGA-Paper-Statements:thm:cvg-closure+1-0}{%
\isakeywordONE{thm}\isamarkupfalse%
\ cvg{\isacharunderscore}{\kern0pt}closure%
\isanewline%
}%
\SNIP{SIGA-Paper-Statements:thm:cvg-closure+1-1}{%
\isa{{\isasymlbrakk}\isaconst{c{\isadigit{3}}x{\isacharunderscore}{\kern0pt}cnvG}\ \isavar{slt}\ \isavar{sR}\ \isavar{E}\ \isavar{ar}\ \isavar{lv}\ \isavar{ante}\ \isavar{bnd}\ \isavar{PhiL}\ \isavar{spsL}\ \isavar{PhiH}\ \isavar{spsH}\ \isavar{G}\ \isavar{X}{\isacharsemicolon}{\kern0pt}\ \isaconst{wfcW}\ {\isacharparenleft}{\kern0pt}\isaconst{wftx}\ \isavar{E}{\isacharparenright}{\kern0pt}\ \isavar{{\isasymDelta}}{\isacharsemicolon}{\kern0pt}\ \isaconst{wft}\ \isavar{z}{\isacharsemicolon}{\kern0pt}\ \isaconst{prf{\isacharunderscore}{\kern0pt}derives{\isachardot}{\kern0pt}entails}\ {\isacharparenleft}{\kern0pt}\isaconst{sri{\isacharunderscore}{\kern0pt}host{\isachardot}{\kern0pt}sri{\isacharunderscore}{\kern0pt}derives}\ \isavar{E}\ \isavar{ar}\ \isavar{ante}\ {\isacharparenleft}{\kern0pt}\isaconst{sri{\isacharunderscore}{\kern0pt}tab{\isachardot}{\kern0pt}sgf{\isacharunderscore}{\kern0pt}gfix}\ \isavar{E}\ \isavar{ar}{\isacharparenright}{\kern0pt}\ \isavar{bnd}{\isacharparenright}{\kern0pt}\ \isavar{{\isasymDelta}}\ {\isacharparenleft}{\kern0pt}\isaconst{gsub}\ {\isacharparenleft}{\kern0pt}\isactrlbold {\isasymlambda}\isaconst{c{\isadigit{3}}x{\isacharunderscore}{\kern0pt}cnvG{\isachardot}{\kern0pt}cvgM}\ \isavar{PhiL}\ \isavar{spsL}\ \isavar{G}{\isacharparenright}{\kern0pt}\ \isavar{z}\ \isavar{PhiH}{\isacharparenright}{\kern0pt}{\isasymrbrakk}\ {\isasymLongrightarrow}\ \isaconst{prf{\isacharunderscore}{\kern0pt}derives{\isachardot}{\kern0pt}entails}\ {\isacharparenleft}{\kern0pt}\isaconst{sri{\isacharunderscore}{\kern0pt}host{\isachardot}{\kern0pt}sri{\isacharunderscore}{\kern0pt}derives}\ \isavar{E}\ \isavar{ar}\ \isavar{ante}\ {\isacharparenleft}{\kern0pt}\isaconst{sri{\isacharunderscore}{\kern0pt}tab{\isachardot}{\kern0pt}sgf{\isacharunderscore}{\kern0pt}gfix}\ \isavar{E}\ \isavar{ar}{\isacharparenright}{\kern0pt}\ \isavar{bnd}{\isacharparenright}{\kern0pt}\ \isavar{{\isasymDelta}}\ {\isacharparenleft}{\kern0pt}\isaconst{bsub}\ \isavar{z}\ {\isacharparenleft}{\kern0pt}\isaconst{c{\isadigit{3}}x{\isacharunderscore}{\kern0pt}cnvG{\isachardot}{\kern0pt}cvgM}\ \isavar{PhiL}\ \isavar{spsL}\ \isavar{G}{\isacharparenright}{\kern0pt}{\isacharparenright}{\kern0pt}}%
}%
\SNIP{SIGA-Paper-Statements:context:c3x-fkU+1-0}{%
\isakeywordONE{context}\isamarkupfalse%
\ c{\isadigit{3}}x{\isacharunderscore}{\kern0pt}fkU%
}%
\SNIP{SIGA-Paper-Statements:thm:c3x-ConL-gen+1-0}{%
\isakeywordONE{thm}\isamarkupfalse%
\ c{\isadigit{3}}x{\isacharunderscore}{\kern0pt}ConL{\isacharunderscore}{\kern0pt}gen%
\isanewline%
}%
\SNIP{SIGA-Paper-Statements:thm:c3x-ConL-gen+1-1}{%
\isa{{\isasymlbrakk}\isaconst{c{\isadigit{3}}x{\isacharunderscore}{\kern0pt}fkU}\ \isavar{slt}\ \isavar{sR}\ \isavar{E}\ \isavar{ar}\ \isavar{lv}\ \isavar{ante}\ \isavar{bnd}\ \isavar{Phi}\ \isavar{sps}\ \isavar{Gz}\ \isavar{Wd}\ \isavar{kT}\ \isavar{kH}\ \isavar{pT}\ \isavar{pH}\ \isavar{sT}\ \isavar{E{\isadigit{0}}{\isachardot}{\kern0pt}{\isadigit{0}}}\ \isavar{Mi}\ \isavar{Ar}\ \isavar{Tm}\ \isavar{ks}{\isacharsemicolon}{\kern0pt}\ \isavar{Wd}\ {\isacharequal}{\kern0pt}\ \isaconst{wftXdIdx}\ \isaconst{miU}{\isacharsemicolon}{\kern0pt}\ \isavar{Gz}\ {\isacharequal}{\kern0pt}\ \isaconst{fkiGzU}{\isacharsemicolon}{\kern0pt}\ \isaconst{c{\isadigit{3}}x{\isacharunderscore}{\kern0pt}trc{\isachardot}{\kern0pt}c{\isadigit{3}}x{\isacharunderscore}{\kern0pt}riSC}\ \isavar{E}\ \isavar{ar}\ \isavar{ante}\ \isavar{bnd}\ \isavar{sps}{\isacharsemicolon}{\kern0pt}\ \isaconst{c{\isadigit{3}}x{\isacharunderscore}{\kern0pt}trc{\isachardot}{\kern0pt}c{\isadigit{3}}x{\isacharunderscore}{\kern0pt}riIN}\ \isavar{E}\ \isavar{ar}\ \isavar{ante}\ \isavar{bnd}\ \isavar{Phi}\ \isavar{sps}{\isacharsemicolon}{\kern0pt}\ \isaconst{c{\isadigit{3}}x{\isacharunderscore}{\kern0pt}trc{\isachardot}{\kern0pt}c{\isadigit{3}}x{\isacharunderscore}{\kern0pt}riCO}\ \isavar{E}\ \isavar{ar}\ \isavar{ante}\ \isavar{bnd}\ \isavar{Phi}\ \isavar{sps}{\isacharsemicolon}{\kern0pt}\ \isaconst{distinct}\ {\isacharparenleft}{\kern0pt}\isaconst{map}\ \isaconst{sp{\isacharunderscore}{\kern0pt}k}\ \isavar{sps}{\isacharparenright}{\kern0pt}{\isacharsemicolon}{\kern0pt}\ {\isasymAnd}\isabound{d}{\isachardot}{\kern0pt}\ \isavar{sT}\ \isabound{d}\ {\isacharequal}{\kern0pt}\ \isabound{d}\ \isactrlbold N{\isasymrbrakk}\ {\isasymLongrightarrow}\ \isaconst{prf{\isacharunderscore}{\kern0pt}derives{\isachardot}{\kern0pt}entails}\ {\isacharparenleft}{\kern0pt}\isaconst{sri{\isacharunderscore}{\kern0pt}host{\isachardot}{\kern0pt}sri{\isacharunderscore}{\kern0pt}derives}\ \isavar{E}\ \isavar{ar}\ \isavar{ante}\ {\isacharparenleft}{\kern0pt}\isaconst{sri{\isacharunderscore}{\kern0pt}tab{\isachardot}{\kern0pt}sgf{\isacharunderscore}{\kern0pt}gfix}\ \isavar{E}\ \isavar{ar}{\isacharparenright}{\kern0pt}\ \isavar{bnd}{\isacharparenright}{\kern0pt}\ {\isasymemptyset}\ {\isacharparenleft}{\kern0pt}\isactrlbold A\ \isactrlbold {\isasymcdot}\ {\isacharparenleft}{\kern0pt}\isactrlbold {\isasymlambda}{\isacharparenleft}{\kern0pt}\isactrlbold {\isasymnot}\isaconst{iChkD}\ {\isacharparenleft}{\kern0pt}\isaconst{drvChkIdxG}\ {\isacharparenleft}{\kern0pt}\isaconst{hostL}\ \isavar{Mi}\ \isavar{Ar}\ \isavar{Tm}\ {\isacharparenleft}{\kern0pt}\isaconst{hostLx}\ \isavar{Mi}\ {\isacharparenleft}{\kern0pt}\isaconst{chkGfixXIdx}\ {\isacharparenleft}{\kern0pt}\isaconst{miG}\ \isavar{Mi}{\isacharparenright}{\kern0pt}\ \isavar{Ar}\ {\isacharparenleft}{\kern0pt}\isaconst{wftXdIdx}\ {\isacharparenleft}{\kern0pt}\isaconst{miG}\ \isavar{Mi}{\isacharparenright}{\kern0pt}{\isacharparenright}{\kern0pt}{\isacharparenright}{\kern0pt}{\isacharparenright}{\kern0pt}{\isacharparenright}{\kern0pt}{\isacharparenright}{\kern0pt}\ \isactrlbold v\isactrlsub {\isadigit{0}}\ \isaconst{cEq{\isadigit{0}}{\isadigit{1}}}{\isacharparenright}{\kern0pt}{\isacharparenright}{\kern0pt}{\isacharparenright}{\kern0pt}}%
}%
\SNIP{SIGA-Paper-Statements:thm:c3x-snd-hostL+1-0}{%
\isakeywordONE{thm}\isamarkupfalse%
\ c{\isadigit{3}}x{\isacharunderscore}{\kern0pt}snd{\isacharunderscore}{\kern0pt}hostL%
\isanewline%
}%
\SNIP{SIGA-Paper-Statements:thm:c3x-snd-hostL+1-1}{%
\isa{{\isasymlbrakk}\isaconst{c{\isadigit{3}}x{\isacharunderscore}{\kern0pt}fkU}\ \isavar{slt}\ \isavar{sR}\ \isavar{E}\ \isavar{ar}\ \isavar{lv}\ \isavar{ante}\ \isavar{bnd}\ \isavar{Phi}\ \isavar{sps}\ \isavar{Gz}\ \isavar{Wd}\ \isavar{kT}\ \isavar{kH}\ \isavar{pT}\ \isavar{pH}\ \isavar{sT}\ \isavar{E{\isadigit{0}}{\isachardot}{\kern0pt}{\isadigit{0}}}\ \isavar{Mi}\ \isavar{Ar}\ \isavar{Tm}\ \isavar{ks}{\isacharsemicolon}{\kern0pt}\ \isavar{Wd}\ {\isacharequal}{\kern0pt}\ \isaconst{wftXdIdx}\ \isaconst{miU}{\isacharsemicolon}{\kern0pt}\ \isaconst{ndTblWG{\isacharunderscore}{\kern0pt}U}\ \isavar{Dt}{\isacharsemicolon}{\kern0pt}\ \isaconst{c{\isadigit{3}}x{\isacharunderscore}{\kern0pt}trc{\isachardot}{\kern0pt}c{\isadigit{3}}x{\isacharunderscore}{\kern0pt}riSC}\ \isavar{E}\ \isavar{ar}\ \isavar{ante}\ \isavar{bnd}\ \isavar{sps}{\isacharsemicolon}{\kern0pt}\ \isaconst{c{\isadigit{3}}x{\isacharunderscore}{\kern0pt}trc{\isachardot}{\kern0pt}c{\isadigit{3}}x{\isacharunderscore}{\kern0pt}riIN}\ \isavar{E}\ \isavar{ar}\ \isavar{ante}\ \isavar{bnd}\ \isavar{Phi}\ \isavar{sps}{\isacharsemicolon}{\kern0pt}\ \isaconst{c{\isadigit{3}}x{\isacharunderscore}{\kern0pt}trc{\isachardot}{\kern0pt}c{\isadigit{3}}x{\isacharunderscore}{\kern0pt}riCO}\ \isavar{E}\ \isavar{ar}\ \isavar{ante}\ \isavar{bnd}\ \isavar{Phi}\ \isavar{sps}{\isacharsemicolon}{\kern0pt}\ \isaconst{distinct}\ {\isacharparenleft}{\kern0pt}\isaconst{map}\ \isaconst{sp{\isacharunderscore}{\kern0pt}k}\ \isavar{sps}{\isacharparenright}{\kern0pt}{\isacharsemicolon}{\kern0pt}\ {\isasymAnd}\isabound{{\isasymTheta}}\ \isabound{z}\ \isabound{p}\ \isabound{m}\ \isabound{c}{\isachardot}{\kern0pt}\ {\isasymlbrakk}\isaconst{wfcW}\ {\isacharparenleft}{\kern0pt}\isaconst{wftx}\ \isavar{E}{\isacharparenright}{\kern0pt}\ \isabound{{\isasymTheta}}{\isacharsemicolon}{\kern0pt}\ \isaconst{wft}\ \isabound{z}{\isacharsemicolon}{\kern0pt}\ \isaconst{wft}\ \isabound{p}{\isacharsemicolon}{\kern0pt}\ \isaconst{wft}\ \isabound{m}{\isacharsemicolon}{\kern0pt}\ \isaconst{prf{\isacharunderscore}{\kern0pt}derives{\isachardot}{\kern0pt}entails}\ {\isacharparenleft}{\kern0pt}\isaconst{sri{\isacharunderscore}{\kern0pt}host{\isachardot}{\kern0pt}sri{\isacharunderscore}{\kern0pt}derives}\ \isavar{E}\ \isavar{ar}\ \isavar{ante}\ {\isacharparenleft}{\kern0pt}\isaconst{sri{\isacharunderscore}{\kern0pt}tab{\isachardot}{\kern0pt}sgf{\isacharunderscore}{\kern0pt}gfix}\ \isavar{E}\ \isavar{ar}{\isacharparenright}{\kern0pt}\ \isavar{bnd}{\isacharparenright}{\kern0pt}\ \isabound{{\isasymTheta}}\ {\isacharparenleft}{\kern0pt}\isaconst{fcAnd}\ {\isacharparenleft}{\kern0pt}\isaconst{c{\isadigit{3}}xDL}\ {\isacharparenleft}{\kern0pt}\isaconst{miG}\ \isavar{Mi}{\isacharparenright}{\kern0pt}\ \isavar{Ar}\ \isabound{z}\ \isabound{p}\ \isabound{m}{\isacharparenright}{\kern0pt}{\isacharparenright}{\kern0pt}{\isacharsemicolon}{\kern0pt}\ \isaconst{c{\isadigit{3}}x{\isacharunderscore}{\kern0pt}tr{\isachardot}{\kern0pt}c{\isadigit{3}}x{\isacharunderscore}{\kern0pt}Nw}\ \isavar{E}\ \isavar{ar}\ \isavar{ante}\ \isavar{bnd}\ \isabound{{\isasymTheta}}\ \isabound{c}{\isasymrbrakk}\ {\isasymLongrightarrow}\ \isaconst{prf{\isacharunderscore}{\kern0pt}derives{\isachardot}{\kern0pt}entails}\ {\isacharparenleft}{\kern0pt}\isaconst{sri{\isacharunderscore}{\kern0pt}host{\isachardot}{\kern0pt}sri{\isacharunderscore}{\kern0pt}derives}\ \isavar{E}\ \isavar{ar}\ \isavar{ante}\ {\isacharparenleft}{\kern0pt}\isaconst{sri{\isacharunderscore}{\kern0pt}tab{\isachardot}{\kern0pt}sgf{\isacharunderscore}{\kern0pt}gfix}\ \isavar{E}\ \isavar{ar}{\isacharparenright}{\kern0pt}\ \isavar{bnd}{\isacharparenright}{\kern0pt}\ \isabound{{\isasymTheta}}\ {\isacharparenleft}{\kern0pt}\isavar{sT}\ {\isacharparenleft}{\kern0pt}\isaconst{trP}\ \isactrlbold {\isadigit{0}}\ {\isacharparenleft}{\kern0pt}\isaconst{iSubM}\ {\isacharparenleft}{\kern0pt}\isaconst{updSubM}\ {\isacharparenleft}{\kern0pt}\isaconst{fcS{\isadigit{0}}}\ \isabound{z}\ \isabound{p}\ \isabound{c}{\isacharparenright}{\kern0pt}\ {\isacharparenleft}{\kern0pt}\isactrlbold n\isaconst{Suc}\ {\isadigit{0}}{\isacharparenright}{\kern0pt}\ {\isacharparenleft}{\kern0pt}\isaconst{fcQC}\ \isabound{z}\ \isabound{m}{\isacharparenright}{\kern0pt}{\isacharparenright}{\kern0pt}\ \isabound{p}{\isacharparenright}{\kern0pt}\ {\isacharparenleft}{\kern0pt}\isactrlbold n\isaconst{Suc}\ {\isadigit{0}}{\isacharparenright}{\kern0pt}{\isacharparenright}{\kern0pt}{\isacharparenright}{\kern0pt}{\isacharsemicolon}{\kern0pt}\ \isavar{D}\ {\isasymin}\ \isaconst{set}\ {\isacharparenleft}{\kern0pt}\isaconst{hostL}\ \isavar{Mi}\ \isavar{Ar}\ \isavar{Tm}\ {\isacharparenleft}{\kern0pt}\isaconst{hostLx}\ \isavar{Mi}\ {\isacharparenleft}{\kern0pt}\isaconst{chkGfixXIdx}\ {\isacharparenleft}{\kern0pt}\isaconst{miG}\ \isavar{Mi}{\isacharparenright}{\kern0pt}\ \isavar{Ar}\ {\isacharparenleft}{\kern0pt}\isaconst{wftXdIdx}\ {\isacharparenleft}{\kern0pt}\isaconst{miG}\ \isavar{Mi}{\isacharparenright}{\kern0pt}{\isacharparenright}{\kern0pt}{\isacharparenright}{\kern0pt}{\isacharparenright}{\kern0pt}{\isacharparenright}{\kern0pt}{\isasymrbrakk}\ {\isasymLongrightarrow}\ \isaconst{c{\isadigit{3}}x{\isacharunderscore}{\kern0pt}fk{\isadigit{0}}{\isachardot}{\kern0pt}c{\isadigit{3}}xSnd}\ \isavar{E}\ \isavar{ar}\ \isavar{ante}\ \isavar{bnd}\ \isavar{Phi}\ \isavar{Gz}\ \isavar{kH}\ \isavar{pH}\ \isavar{Dt}\ \isavar{D}}%
}%
\SNIP{SIGA-Paper-Statements:thm:c3x-snd-hostLI+1-0}{%
\isakeywordONE{thm}\isamarkupfalse%
\ c{\isadigit{3}}x{\isacharunderscore}{\kern0pt}snd{\isacharunderscore}{\kern0pt}hostLI%
\isanewline%
}%
\SNIP{SIGA-Paper-Statements:thm:c3x-snd-hostLI+1-1}{%
\isa{{\isasymlbrakk}\isaconst{c{\isadigit{3}}x{\isacharunderscore}{\kern0pt}fkU}\ \isavar{slt}\ \isavar{sR}\ \isavar{E}\ \isavar{ar}\ \isavar{lv}\ \isavar{ante}\ \isavar{bnd}\ \isavar{Phi}\ \isavar{sps}\ \isavar{Gz}\ \isavar{Wd}\ \isavar{kT}\ \isavar{kH}\ \isavar{pT}\ \isavar{pH}\ \isavar{sT}\ \isavar{E{\isadigit{0}}{\isachardot}{\kern0pt}{\isadigit{0}}}\ \isavar{Mi}\ \isavar{Ar}\ \isavar{Tm}\ \isavar{ks}{\isacharsemicolon}{\kern0pt}\ \isavar{Wd}\ {\isacharequal}{\kern0pt}\ \isaconst{wftXdIdx}\ \isaconst{miU}{\isacharsemicolon}{\kern0pt}\ \isaconst{ndTblWG{\isacharunderscore}{\kern0pt}U}\ \isavar{Dt}{\isacharsemicolon}{\kern0pt}\ \isaconst{c{\isadigit{3}}x{\isacharunderscore}{\kern0pt}trc{\isachardot}{\kern0pt}c{\isadigit{3}}x{\isacharunderscore}{\kern0pt}riSC}\ \isavar{E}\ \isavar{ar}\ \isavar{ante}\ \isavar{bnd}\ \isavar{sps}{\isacharsemicolon}{\kern0pt}\ \isaconst{c{\isadigit{3}}x{\isacharunderscore}{\kern0pt}trc{\isachardot}{\kern0pt}c{\isadigit{3}}x{\isacharunderscore}{\kern0pt}riIN}\ \isavar{E}\ \isavar{ar}\ \isavar{ante}\ \isavar{bnd}\ \isavar{Phi}\ \isavar{sps}{\isacharsemicolon}{\kern0pt}\ \isaconst{distinct}\ {\isacharparenleft}{\kern0pt}\isaconst{map}\ \isaconst{sp{\isacharunderscore}{\kern0pt}k}\ \isavar{sps}{\isacharparenright}{\kern0pt}{\isacharsemicolon}{\kern0pt}\ {\isasymAnd}\isabound{{\isasymTheta}}\ \isabound{z}\ \isabound{p}\ \isabound{m}\ \isabound{c}{\isachardot}{\kern0pt}\ {\isasymlbrakk}\isaconst{wfcW}\ {\isacharparenleft}{\kern0pt}\isaconst{wftx}\ \isavar{E}{\isacharparenright}{\kern0pt}\ \isabound{{\isasymTheta}}{\isacharsemicolon}{\kern0pt}\ \isaconst{wft}\ \isabound{z}{\isacharsemicolon}{\kern0pt}\ \isaconst{wft}\ \isabound{p}{\isacharsemicolon}{\kern0pt}\ \isaconst{wft}\ \isabound{m}{\isacharsemicolon}{\kern0pt}\ \isaconst{prf{\isacharunderscore}{\kern0pt}derives{\isachardot}{\kern0pt}entails}\ {\isacharparenleft}{\kern0pt}\isaconst{sri{\isacharunderscore}{\kern0pt}host{\isachardot}{\kern0pt}sri{\isacharunderscore}{\kern0pt}derives}\ \isavar{E}\ \isavar{ar}\ \isavar{ante}\ {\isacharparenleft}{\kern0pt}\isaconst{sri{\isacharunderscore}{\kern0pt}tab{\isachardot}{\kern0pt}sgf{\isacharunderscore}{\kern0pt}gfix}\ \isavar{E}\ \isavar{ar}{\isacharparenright}{\kern0pt}\ \isavar{bnd}{\isacharparenright}{\kern0pt}\ \isabound{{\isasymTheta}}\ {\isacharparenleft}{\kern0pt}\isaconst{fcAnd}\ {\isacharparenleft}{\kern0pt}\isaconst{c{\isadigit{3}}xDL}\ {\isacharparenleft}{\kern0pt}\isaconst{miG}\ \isavar{Mi}{\isacharparenright}{\kern0pt}\ \isavar{Ar}\ \isabound{z}\ \isabound{p}\ \isabound{m}{\isacharparenright}{\kern0pt}{\isacharparenright}{\kern0pt}{\isacharsemicolon}{\kern0pt}\ \isaconst{c{\isadigit{3}}x{\isacharunderscore}{\kern0pt}tr{\isachardot}{\kern0pt}c{\isadigit{3}}x{\isacharunderscore}{\kern0pt}Nw}\ \isavar{E}\ \isavar{ar}\ \isavar{ante}\ \isavar{bnd}\ \isabound{{\isasymTheta}}\ \isabound{c}{\isasymrbrakk}\ {\isasymLongrightarrow}\ \isaconst{prf{\isacharunderscore}{\kern0pt}derives{\isachardot}{\kern0pt}entails}\ {\isacharparenleft}{\kern0pt}\isaconst{sri{\isacharunderscore}{\kern0pt}host{\isachardot}{\kern0pt}sri{\isacharunderscore}{\kern0pt}derives}\ \isavar{E}\ \isavar{ar}\ \isavar{ante}\ {\isacharparenleft}{\kern0pt}\isaconst{sri{\isacharunderscore}{\kern0pt}tab{\isachardot}{\kern0pt}sgf{\isacharunderscore}{\kern0pt}gfix}\ \isavar{E}\ \isavar{ar}{\isacharparenright}{\kern0pt}\ \isavar{bnd}{\isacharparenright}{\kern0pt}\ \isabound{{\isasymTheta}}\ {\isacharparenleft}{\kern0pt}\isavar{sT}\ {\isacharparenleft}{\kern0pt}\isaconst{trP}\ \isactrlbold {\isadigit{0}}\ {\isacharparenleft}{\kern0pt}\isaconst{iSubM}\ {\isacharparenleft}{\kern0pt}\isaconst{updSubM}\ {\isacharparenleft}{\kern0pt}\isaconst{fcS{\isadigit{0}}}\ \isabound{z}\ \isabound{p}\ \isabound{c}{\isacharparenright}{\kern0pt}\ {\isacharparenleft}{\kern0pt}\isactrlbold n\isaconst{Suc}\ {\isadigit{0}}{\isacharparenright}{\kern0pt}\ {\isacharparenleft}{\kern0pt}\isaconst{fcQC}\ \isabound{z}\ \isabound{m}{\isacharparenright}{\kern0pt}{\isacharparenright}{\kern0pt}\ \isabound{p}{\isacharparenright}{\kern0pt}\ {\isacharparenleft}{\kern0pt}\isactrlbold n\isaconst{Suc}\ {\isadigit{0}}{\isacharparenright}{\kern0pt}{\isacharparenright}{\kern0pt}{\isacharparenright}{\kern0pt}{\isacharsemicolon}{\kern0pt}\ \isavar{D}\ {\isasymin}\ \isaconst{set}\ {\isacharparenleft}{\kern0pt}\isaconst{c{\isadigit{3}}xHostLI}\ \isavar{Mi}\ \isavar{Ar}\ \isavar{Tm}\ {\isacharparenleft}{\kern0pt}\isaconst{hostLx}\ \isavar{Mi}\ {\isacharparenleft}{\kern0pt}\isaconst{chkGfixXIdx}\ {\isacharparenleft}{\kern0pt}\isaconst{miG}\ \isavar{Mi}{\isacharparenright}{\kern0pt}\ \isavar{Ar}\ {\isacharparenleft}{\kern0pt}\isaconst{wftXdIdx}\ {\isacharparenleft}{\kern0pt}\isaconst{miG}\ \isavar{Mi}{\isacharparenright}{\kern0pt}{\isacharparenright}{\kern0pt}{\isacharparenright}{\kern0pt}{\isacharparenright}{\kern0pt}{\isacharparenright}{\kern0pt}{\isasymrbrakk}\ {\isasymLongrightarrow}\ \isaconst{c{\isadigit{3}}x{\isacharunderscore}{\kern0pt}fk{\isadigit{0}}{\isachardot}{\kern0pt}c{\isadigit{3}}xSnd}\ \isavar{E}\ \isavar{ar}\ \isavar{ante}\ \isavar{bnd}\ \isavar{Phi}\ \isavar{Gz}\ \isavar{kH}\ \isavar{pH}\ \isavar{Dt}\ \isavar{D}}%
}%
\SNIP{SIGA-Paper-Statements:context:c3x-fkS+1-0}{%
\isakeywordONE{context}\isamarkupfalse%
\ c{\isadigit{3}}x{\isacharunderscore}{\kern0pt}fkS%
}%
\SNIP{SIGA-Paper-Statements:thm:c3x-snd-sriI+1-0}{%
\isakeywordONE{thm}\isamarkupfalse%
\ c{\isadigit{3}}x{\isacharunderscore}{\kern0pt}snd{\isacharunderscore}{\kern0pt}sriI%
\isanewline%
}%
\SNIP{SIGA-Paper-Statements:thm:c3x-snd-sriI+1-1}{%
\isa{{\isasymlbrakk}\isaconst{c{\isadigit{3}}x{\isacharunderscore}{\kern0pt}fkS}\ \isavar{slt}\ \isavar{sR}\ \isavar{E}\ \isavar{ar}\ \isavar{lv}\ \isavar{ante}\ \isavar{bnd}\ \isavar{Phi}\ \isavar{sps}\ \isavar{Gz}\ \isavar{kT}\ \isavar{kH}\ \isavar{pT}\ \isavar{pH}\ \isavar{sT}\ \isavar{E{\isadigit{0}}{\isachardot}{\kern0pt}{\isadigit{0}}}\ \isavar{Mi}\ \isavar{Ar}\ \isavar{Tm}\ \isavar{ks}{\isacharsemicolon}{\kern0pt}\ \isaconst{ndTblWG{\isacharunderscore}{\kern0pt}U}\ \isavar{Dt}{\isacharsemicolon}{\kern0pt}\ \isaconst{c{\isadigit{3}}x{\isacharunderscore}{\kern0pt}trc{\isachardot}{\kern0pt}c{\isadigit{3}}x{\isacharunderscore}{\kern0pt}riSC}\ \isavar{E}\ \isavar{ar}\ \isavar{ante}\ \isavar{bnd}\ \isavar{sps}{\isacharsemicolon}{\kern0pt}\ \isaconst{c{\isadigit{3}}x{\isacharunderscore}{\kern0pt}trc{\isachardot}{\kern0pt}c{\isadigit{3}}x{\isacharunderscore}{\kern0pt}riIN}\ \isavar{E}\ \isavar{ar}\ \isavar{ante}\ \isavar{bnd}\ \isavar{Phi}\ \isavar{sps}{\isasymrbrakk}\ {\isasymLongrightarrow}\ \isaconst{c{\isadigit{3}}x{\isacharunderscore}{\kern0pt}fk{\isadigit{0}}{\isachardot}{\kern0pt}c{\isadigit{3}}xSnd}\ \isavar{E}\ \isavar{ar}\ \isavar{ante}\ \isavar{bnd}\ \isavar{Phi}\ \isavar{Gz}\ \isavar{kH}\ \isavar{pH}\ \isavar{Dt}\ {\isacharparenleft}{\kern0pt}\isaconst{chkSriIIdx}\ \isavar{Mi}\ \isavar{Ar}\ \isavar{Tm}{\isacharparenright}{\kern0pt}}%
}%
\SNIP{SIGA-Paper-Statements:thm:c3x-snd-sriE+1-0}{%
\isakeywordONE{thm}\isamarkupfalse%
\ c{\isadigit{3}}x{\isacharunderscore}{\kern0pt}snd{\isacharunderscore}{\kern0pt}sriE%
\isanewline%
}%
\SNIP{SIGA-Paper-Statements:thm:c3x-snd-sriE+1-1}{%
\isa{{\isasymlbrakk}\isaconst{c{\isadigit{3}}x{\isacharunderscore}{\kern0pt}fkS}\ \isavar{slt}\ \isavar{sR}\ \isavar{E}\ \isavar{ar}\ \isavar{lv}\ \isavar{ante}\ \isavar{bnd}\ \isavar{Phi}\ \isavar{sps}\ \isavar{Gz}\ \isavar{kT}\ \isavar{kH}\ \isavar{pT}\ \isavar{pH}\ \isavar{sT}\ \isavar{E{\isadigit{0}}{\isachardot}{\kern0pt}{\isadigit{0}}}\ \isavar{Mi}\ \isavar{Ar}\ \isavar{Tm}\ \isavar{ks}{\isacharsemicolon}{\kern0pt}\ \isaconst{ndTblWG{\isacharunderscore}{\kern0pt}U}\ \isavar{Dt}{\isacharsemicolon}{\kern0pt}\ \isaconst{c{\isadigit{3}}x{\isacharunderscore}{\kern0pt}trc{\isachardot}{\kern0pt}c{\isadigit{3}}x{\isacharunderscore}{\kern0pt}riCO}\ \isavar{E}\ \isavar{ar}\ \isavar{ante}\ \isavar{bnd}\ \isavar{Phi}\ \isavar{sps}{\isacharsemicolon}{\kern0pt}\ \isaconst{distinct}\ {\isacharparenleft}{\kern0pt}\isaconst{map}\ \isaconst{sp{\isacharunderscore}{\kern0pt}k}\ \isavar{sps}{\isacharparenright}{\kern0pt}{\isasymrbrakk}\ {\isasymLongrightarrow}\ \isaconst{c{\isadigit{3}}x{\isacharunderscore}{\kern0pt}fk{\isadigit{0}}{\isachardot}{\kern0pt}c{\isadigit{3}}xSnd}\ \isavar{E}\ \isavar{ar}\ \isavar{ante}\ \isavar{bnd}\ \isavar{Phi}\ \isavar{Gz}\ \isavar{kH}\ \isavar{pH}\ \isavar{Dt}\ {\isacharparenleft}{\kern0pt}\isaconst{chkSriEIdx}\ \isavar{Mi}\ \isavar{Ar}\ \isavar{Tm}{\isacharparenright}{\kern0pt}}%
}%
\SNIP{SIGA-Paper-Statements:context:c3x-pair+1-0}{%
\isakeywordONE{context}\isamarkupfalse%
\ c{\isadigit{3}}x{\isacharunderscore}{\kern0pt}pair%
}%
\SNIP{SIGA-Paper-Statements:thm:c3x-incl+1-0}{%
\isakeywordONE{thm}\isamarkupfalse%
\ c{\isadigit{3}}x{\isacharunderscore}{\kern0pt}incl%
\isanewline%
}%
\SNIP{SIGA-Paper-Statements:thm:c3x-incl+1-1}{%
\isa{{\isasymlbrakk}\isaconst{c{\isadigit{3}}x{\isacharunderscore}{\kern0pt}pair}\ \isavar{slt}\ \isavar{sR}\ \isavar{E}\ \isavar{ar}\ \isavar{lv}\ \isavar{ante}\ \isavar{bnd}\ \isavar{PhiL}\ \isavar{spsL}\ \isavar{PhiH}\ \isavar{spsH}{\isacharsemicolon}{\kern0pt}\ \isaconst{prf{\isacharunderscore}{\kern0pt}derives{\isachardot}{\kern0pt}entails}\ {\isacharparenleft}{\kern0pt}\isaconst{sri{\isacharunderscore}{\kern0pt}host{\isachardot}{\kern0pt}sri{\isacharunderscore}{\kern0pt}derives}\ \isavar{E}\ \isavar{ar}\ \isavar{ante}\ {\isacharparenleft}{\kern0pt}\isaconst{sri{\isacharunderscore}{\kern0pt}tab{\isachardot}{\kern0pt}sgf{\isacharunderscore}{\kern0pt}gfix}\ \isavar{E}\ \isavar{ar}{\isacharparenright}{\kern0pt}\ \isavar{bnd}{\isacharparenright}{\kern0pt}\ \isavar{{\isasymGamma}}\ {\isacharparenleft}{\kern0pt}\isaconst{trmGfix}\ \isavar{PhiL}\ \isactrlbold {\isasymcdot}\ \isavar{j}{\isacharparenright}{\kern0pt}{\isacharsemicolon}{\kern0pt}\ \isaconst{prf{\isacharunderscore}{\kern0pt}derives{\isachardot}{\kern0pt}entails}\ {\isacharparenleft}{\kern0pt}\isaconst{sri{\isacharunderscore}{\kern0pt}host{\isachardot}{\kern0pt}sri{\isacharunderscore}{\kern0pt}derives}\ \isavar{E}\ \isavar{ar}\ \isavar{ante}\ {\isacharparenleft}{\kern0pt}\isaconst{sri{\isacharunderscore}{\kern0pt}tab{\isachardot}{\kern0pt}sgf{\isacharunderscore}{\kern0pt}gfix}\ \isavar{E}\ \isavar{ar}{\isacharparenright}{\kern0pt}\ \isavar{bnd}{\isacharparenright}{\kern0pt}\ \isavar{{\isasymGamma}}\ {\isacharparenleft}{\kern0pt}\isavar{j}\ \isactrlbold N{\isacharparenright}{\kern0pt}{\isacharsemicolon}{\kern0pt}\ \isaconst{wft}\ \isavar{j}{\isasymrbrakk}\ {\isasymLongrightarrow}\ \isaconst{prf{\isacharunderscore}{\kern0pt}derives{\isachardot}{\kern0pt}entails}\ {\isacharparenleft}{\kern0pt}\isaconst{sri{\isacharunderscore}{\kern0pt}host{\isachardot}{\kern0pt}sri{\isacharunderscore}{\kern0pt}derives}\ \isavar{E}\ \isavar{ar}\ \isavar{ante}\ {\isacharparenleft}{\kern0pt}\isaconst{sri{\isacharunderscore}{\kern0pt}tab{\isachardot}{\kern0pt}sgf{\isacharunderscore}{\kern0pt}gfix}\ \isavar{E}\ \isavar{ar}{\isacharparenright}{\kern0pt}\ \isavar{bnd}{\isacharparenright}{\kern0pt}\ \isavar{{\isasymGamma}}\ {\isacharparenleft}{\kern0pt}\isaconst{trmGfix}\ \isavar{PhiH}\ \isactrlbold {\isasymcdot}\ \isavar{j}{\isacharparenright}{\kern0pt}}%
}%
\SNIP{SIGA-Paper-Statements:context:c3x-trc+2-0}{%
\isakeywordONE{context}\isamarkupfalse%
\ c{\isadigit{3}}x{\isacharunderscore}{\kern0pt}trc%
}%
\SNIP{SIGA-Paper-Statements:thm:c3x-NA-spT+1-0}{%
\isakeywordONE{thm}\isamarkupfalse%
\ c{\isadigit{3}}x{\isacharunderscore}{\kern0pt}NA{\isacharunderscore}{\kern0pt}spT%
\isanewline%
}%
\SNIP{SIGA-Paper-Statements:thm:c3x-NA-spT+1-1}{%
\isa{{\isasymlbrakk}\isaconst{c{\isadigit{3}}x{\isacharunderscore}{\kern0pt}trc}\ \isavar{slt}\ \isavar{sR}\ \isavar{E}\ \isavar{ar}\ \isavar{lv}\ \isavar{ante}\ \isavar{Phi}\ \isavar{sps}{\isacharsemicolon}{\kern0pt}\ \isavar{sp}\ {\isasymin}\ \isaconst{set}\ {\isacharparenleft}{\kern0pt}\isaconst{c{\isadigit{3}}x{\isacharunderscore}{\kern0pt}spT}\ \isavar{T}\ \isavar{kU}\ \isavar{kUH}{\isacharparenright}{\kern0pt}{\isacharsemicolon}{\kern0pt}\ \isaconst{kar{\isadigit{2}}}\ \isavar{T}{\isacharsemicolon}{\kern0pt}\ \isaconst{Syntax{\isacharunderscore}{\kern0pt}Term{\isachardot}{\kern0pt}closed}\ \isavar{T}{\isacharsemicolon}{\kern0pt}\ \isavar{ante}\ \isavar{kU}\ {\isacharbrackleft}{\kern0pt}\isactrlbold v\isactrlsub {\isadigit{0}}{\isacharbrackright}{\kern0pt}\ {\isacharequal}{\kern0pt}\ \isavar{T}\ \isactrlbold {\isasymcdot}\ \isactrlbold v\isactrlsub {\isadigit{0}}{\isacharsemicolon}{\kern0pt}\ \isavar{ante}\ \isavar{kUH}\ {\isacharbrackleft}{\kern0pt}\isactrlbold v\isactrlsub {\isadigit{0}}{\isacharcomma}{\kern0pt}\ \isaconst{trmVar}\ {\isadigit{1}}{\isacharbrackright}{\kern0pt}\ {\isacharequal}{\kern0pt}\ \isaconst{HypT}\ \isavar{T}\ \isactrlbold v\isactrlsub {\isadigit{0}}\ {\isacharparenleft}{\kern0pt}\isaconst{trmVar}\ {\isadigit{1}}{\isacharparenright}{\kern0pt}{\isacharsemicolon}{\kern0pt}\ \isaconst{length}\ \isavar{ws}\ {\isacharequal}{\kern0pt}\ \isaconst{sp{\isacharunderscore}{\kern0pt}ar}\ \isavar{sp}{\isacharsemicolon}{\kern0pt}\ \isaconst{wft}\ \isavar{s}{\isacharsemicolon}{\kern0pt}\ \isaconst{prf{\isacharunderscore}{\kern0pt}derives{\isachardot}{\kern0pt}entails}\ {\isacharparenleft}{\kern0pt}\isaconst{sri{\isacharunderscore}{\kern0pt}host{\isachardot}{\kern0pt}sri{\isacharunderscore}{\kern0pt}derives}\ \isavar{E}\ \isavar{ar}\ \isavar{ante}\ {\isacharparenleft}{\kern0pt}\isaconst{sri{\isacharunderscore}{\kern0pt}tab{\isachardot}{\kern0pt}sgf{\isacharunderscore}{\kern0pt}gfix}\ \isavar{E}\ \isavar{ar}{\isacharparenright}{\kern0pt}\ \isavar{bnd}{\isacharparenright}{\kern0pt}\ \isavar{{\isasymGamma}}\ {\isacharparenleft}{\kern0pt}\isavar{s}\ \isactrlbold N{\isacharparenright}{\kern0pt}{\isacharsemicolon}{\kern0pt}\ \isaconst{prf{\isacharunderscore}{\kern0pt}derives{\isachardot}{\kern0pt}entails}\ {\isacharparenleft}{\kern0pt}\isaconst{sri{\isacharunderscore}{\kern0pt}host{\isachardot}{\kern0pt}sri{\isacharunderscore}{\kern0pt}derives}\ \isavar{E}\ \isavar{ar}\ \isavar{ante}\ {\isacharparenleft}{\kern0pt}\isaconst{sri{\isacharunderscore}{\kern0pt}tab{\isachardot}{\kern0pt}sgf{\isacharunderscore}{\kern0pt}gfix}\ \isavar{E}\ \isavar{ar}{\isacharparenright}{\kern0pt}\ \isavar{bnd}{\isacharparenright}{\kern0pt}\ \isavar{{\isasymGamma}}\ {\isacharparenleft}{\kern0pt}\isaconst{sigWfGnChkU}\ \isactrlbold {\isasymcdot}\ \isavar{s}{\isacharparenright}{\kern0pt}{\isacharsemicolon}{\kern0pt}\ {\isasymforall}\isabound{w}{\isasymin}\isaconst{set}\ \isavar{ws}{\isachardot}{\kern0pt}\ \isaconst{wft}\ \isabound{w}\ {\isasymand}\ \isaconst{prf{\isacharunderscore}{\kern0pt}derives{\isachardot}{\kern0pt}entails}\ {\isacharparenleft}{\kern0pt}\isaconst{sri{\isacharunderscore}{\kern0pt}host{\isachardot}{\kern0pt}sri{\isacharunderscore}{\kern0pt}derives}\ \isavar{E}\ \isavar{ar}\ \isavar{ante}\ {\isacharparenleft}{\kern0pt}\isaconst{sri{\isacharunderscore}{\kern0pt}tab{\isachardot}{\kern0pt}sgf{\isacharunderscore}{\kern0pt}gfix}\ \isavar{E}\ \isavar{ar}{\isacharparenright}{\kern0pt}\ \isavar{bnd}{\isacharparenright}{\kern0pt}\ \isavar{{\isasymGamma}}\ {\isacharparenleft}{\kern0pt}\isabound{w}\ \isactrlbold N{\isacharparenright}{\kern0pt}{\isasymrbrakk}\ {\isasymLongrightarrow}\ \isaconst{prf{\isacharunderscore}{\kern0pt}derives{\isachardot}{\kern0pt}entails}\ {\isacharparenleft}{\kern0pt}\isaconst{sri{\isacharunderscore}{\kern0pt}host{\isachardot}{\kern0pt}sri{\isacharunderscore}{\kern0pt}derives}\ \isavar{E}\ \isavar{ar}\ \isavar{ante}\ {\isacharparenleft}{\kern0pt}\isaconst{sri{\isacharunderscore}{\kern0pt}tab{\isachardot}{\kern0pt}sgf{\isacharunderscore}{\kern0pt}gfix}\ \isavar{E}\ \isavar{ar}{\isacharparenright}{\kern0pt}\ \isavar{bnd}{\isacharparenright}{\kern0pt}\ \isavar{{\isasymGamma}}\ {\isacharparenleft}{\kern0pt}\isaconst{sp{\isacharunderscore}{\kern0pt}A}\ \isavar{sp}\ \isavar{ws}\ \isactrlbold {\isacharequal}{\kern0pt}\ \isaconst{iSubM}\ {\isacharparenleft}{\kern0pt}\isaconst{c{\isadigit{3}}xUpdN}\ \isavar{s}\ {\isacharparenleft}{\kern0pt}{\isasymlambda}\isabound{j}{\isachardot}{\kern0pt}\ \isaconst{trNumC}\ {\isacharparenleft}{\kern0pt}\isavar{ws}\ {\isacharbang}{\kern0pt}\ \isabound{j}{\isacharparenright}{\kern0pt}{\isacharparenright}{\kern0pt}\ {\isacharparenleft}{\kern0pt}\isaconst{sp{\isacharunderscore}{\kern0pt}ar}\ \isavar{sp}{\isacharparenright}{\kern0pt}{\isacharparenright}{\kern0pt}\ {\isacharparenleft}{\kern0pt}\isactrlbold n{\isasymlbrace}\isavar{ante}\ {\isacharparenleft}{\kern0pt}\isaconst{sp{\isacharunderscore}{\kern0pt}k}\ \isavar{sp}{\isacharparenright}{\kern0pt}\ {\isacharparenleft}{\kern0pt}\isaconst{map}\ \isaconst{trmVar}\ {\isacharbrackleft}{\kern0pt}{\isadigit{0}}{\isachardot}{\kern0pt}{\isachardot}{\kern0pt}{\isacharless}{\kern0pt}\isaconst{sp{\isacharunderscore}{\kern0pt}ar}\ \isavar{sp}{\isacharbrackright}{\kern0pt}{\isacharparenright}{\kern0pt}{\isasymrbrace}{\isacharparenright}{\kern0pt}{\isacharparenright}{\kern0pt}}%
}%
\SNIP{SIGA-Paper-Statements:thm:c3x-riCO-split+1-0}{%
\isakeywordONE{thm}\isamarkupfalse%
\ c{\isadigit{3}}x{\isacharunderscore}{\kern0pt}riCO{\isacharunderscore}{\kern0pt}split%
\isanewline%
}%
\SNIP{SIGA-Paper-Statements:thm:c3x-riCO-split+1-1}{%
\isa{\isaconst{c{\isadigit{3}}x{\isacharunderscore}{\kern0pt}trc}\ \isavar{slt}\ \isavar{sR}\ \isavar{E}\ \isavar{ar}\ \isavar{lv}\ \isavar{ante}\ \isavar{Phi}\ \isavar{sps}\ {\isasymLongrightarrow}\ \isaconst{c{\isadigit{3}}x{\isacharunderscore}{\kern0pt}trc{\isachardot}{\kern0pt}c{\isadigit{3}}x{\isacharunderscore}{\kern0pt}riCO}\ \isavar{E}\ \isavar{ar}\ \isavar{ante}\ \isavar{bnd}\ \isavar{Phi}\ \isavar{sps}\ {\isacharequal}{\kern0pt}\ {\isacharparenleft}{\kern0pt}{\isasymforall}\isabound{sp}{\isasymin}\isaconst{set}\ \isavar{sps}{\isachardot}{\kern0pt}\ \isaconst{c{\isadigit{3}}x{\isacharunderscore}{\kern0pt}trc{\isachardot}{\kern0pt}c{\isadigit{3}}x{\isacharunderscore}{\kern0pt}riCOsp}\ \isavar{E}\ \isavar{ar}\ \isavar{ante}\ \isavar{bnd}\ \isavar{Phi}\ \isabound{sp}{\isacharparenright}{\kern0pt}}%
}%
\SNIP{SIGA-Paper-Statements:context:c3x-trcCG+1-0}{%
\isakeywordONE{context}\isamarkupfalse%
\ c{\isadigit{3}}x{\isacharunderscore}{\kern0pt}trcCG%
}%
\SNIP{SIGA-Paper-Statements:thm:cvg-riCOsp-spT+1-0}{%
\isakeywordONE{thm}\isamarkupfalse%
\ cvg{\isacharunderscore}{\kern0pt}riCOsp{\isacharunderscore}{\kern0pt}spT%
\isanewline%
}%
\SNIP{SIGA-Paper-Statements:thm:cvg-riCOsp-spT+1-1}{%
\isa{{\isasymlbrakk}\isaconst{c{\isadigit{3}}x{\isacharunderscore}{\kern0pt}trcCG}\ \isavar{slt}\ \isavar{sR}\ \isavar{E}\ \isavar{ar}\ \isavar{lv}\ \isavar{ante}\ \isavar{bnd}\ \isavar{Phi}\ \isavar{sps}{\isacharsemicolon}{\kern0pt}\ \isaconst{c{\isadigit{3}}x{\isacharunderscore}{\kern0pt}trcCG}\ \isavar{slt}\ \isavar{sR}\ \isavar{E}\ \isavar{ar}\ \isavar{lv}\ \isavar{ante}\ \isavar{bnd}\ \isavar{PhiL}\ \isavar{spsL}{\isacharsemicolon}{\kern0pt}\ \isaconst{set}\ \isavar{spsL}\ {\isasymsubseteq}\ \isaconst{set}\ \isavar{sps}{\isacharsemicolon}{\kern0pt}\ \isaconst{distinct}\ {\isacharparenleft}{\kern0pt}\isaconst{map}\ \isaconst{sp{\isacharunderscore}{\kern0pt}k}\ \isavar{sps}{\isacharparenright}{\kern0pt}{\isacharsemicolon}{\kern0pt}\ \isaconst{set}\ \isavar{ks}\ {\isasymsubseteq}\ \isaconst{sp{\isacharunderscore}{\kern0pt}k}\ {\isacharbackquote}{\kern0pt}\ \isaconst{set}\ \isavar{spsL}{\isacharsemicolon}{\kern0pt}\ {\isasymforall}\isabound{k}{\isasymin}\isaconst{set}\ \isavar{ks}{\isachardot}{\kern0pt}\ {\isadigit{1}}{\isadigit{0}}\ {\isasymle}\ \isabound{k}{\isacharsemicolon}{\kern0pt}\ \isaconst{wftx}\ {\isacharparenleft}{\kern0pt}\isaconst{set}\ \isavar{ks}{\isacharparenright}{\kern0pt}\ \isavar{T}{\isacharsemicolon}{\kern0pt}\ {\isasymAnd}\isabound{d}{\isachardot}{\kern0pt}\ \isavar{ante}\ \isavar{kU}\ {\isacharbrackleft}{\kern0pt}\isabound{d}{\isacharbrackright}{\kern0pt}\ {\isacharequal}{\kern0pt}\ \isaconst{trmGfix}\ \isavar{PhiL}\ \isactrlbold {\isasymcdot}\ \isabound{d}{\isacharsemicolon}{\kern0pt}\ \isavar{sp}\ {\isasymin}\ \isaconst{set}\ {\isacharparenleft}{\kern0pt}\isaconst{c{\isadigit{3}}x{\isacharunderscore}{\kern0pt}spT}\ \isavar{T}\ \isavar{kU}\ \isavar{kH}{\isacharparenright}{\kern0pt}{\isasymrbrakk}\ {\isasymLongrightarrow}\ \isaconst{c{\isadigit{3}}x{\isacharunderscore}{\kern0pt}trc{\isachardot}{\kern0pt}c{\isadigit{3}}x{\isacharunderscore}{\kern0pt}riCOsp}\ \isavar{E}\ \isavar{ar}\ \isavar{ante}\ \isavar{bnd}\ \isavar{Phi}\ \isavar{sp}}%
}%
\SNIP{SIGA-Paper-Statements:context:c3x-tr+1-0}{%
\isakeywordONE{context}\isamarkupfalse%
\ c{\isadigit{3}}x{\isacharunderscore}{\kern0pt}tr%
}%
\SNIP{SIGA-Paper-Statements:thm:c3x-tr-ind+1-0}{%
\isakeywordONE{thm}\isamarkupfalse%
\ c{\isadigit{3}}x{\isacharunderscore}{\kern0pt}tr{\isacharunderscore}{\kern0pt}ind%
\isanewline%
}%
\SNIP{SIGA-Paper-Statements:thm:c3x-tr-ind+1-1}{%
\isa{{\isasymlbrakk}\isaconst{c{\isadigit{3}}x{\isacharunderscore}{\kern0pt}tr}\ \isavar{slt}\ \isavar{sR}\ \isavar{E}\ \isavar{ar}\ \isavar{lv}\ \isavar{ante}\ \isavar{Phi}{\isacharsemicolon}{\kern0pt}\ \isaconst{wfcW}\ {\isacharparenleft}{\kern0pt}\isaconst{wftx}\ \isavar{E}{\isacharparenright}{\kern0pt}\ \isavar{{\isasymGamma}}{\isacharsemicolon}{\kern0pt}\ \isaconst{wftx}\ \isavar{E}\ \isavar{c}{\isacharsemicolon}{\kern0pt}\ \isaconst{prf{\isacharunderscore}{\kern0pt}derives{\isachardot}{\kern0pt}entails}\ {\isacharparenleft}{\kern0pt}\isaconst{sri{\isacharunderscore}{\kern0pt}host{\isachardot}{\kern0pt}sri{\isacharunderscore}{\kern0pt}derives}\ \isavar{E}\ \isavar{ar}\ \isavar{ante}\ {\isacharparenleft}{\kern0pt}\isaconst{sri{\isacharunderscore}{\kern0pt}tab{\isachardot}{\kern0pt}sgf{\isacharunderscore}{\kern0pt}gfix}\ \isavar{E}\ \isavar{ar}{\isacharparenright}{\kern0pt}\ \isavar{bnd}{\isacharparenright}{\kern0pt}\ \isavar{{\isasymGamma}}\ {\isacharparenleft}{\kern0pt}\isaconst{trmGfix}\ \isavar{Phi}\ \isactrlbold {\isasymcdot}\ \isavar{x}{\isacharparenright}{\kern0pt}{\isacharsemicolon}{\kern0pt}\ \isaconst{prf{\isacharunderscore}{\kern0pt}derives{\isachardot}{\kern0pt}entails}\ {\isacharparenleft}{\kern0pt}\isaconst{sri{\isacharunderscore}{\kern0pt}host{\isachardot}{\kern0pt}sri{\isacharunderscore}{\kern0pt}derives}\ \isavar{E}\ \isavar{ar}\ \isavar{ante}\ {\isacharparenleft}{\kern0pt}\isaconst{sri{\isacharunderscore}{\kern0pt}tab{\isachardot}{\kern0pt}sgf{\isacharunderscore}{\kern0pt}gfix}\ \isavar{E}\ \isavar{ar}{\isacharparenright}{\kern0pt}\ \isavar{bnd}{\isacharparenright}{\kern0pt}\ \isavar{{\isasymGamma}}\ {\isacharparenleft}{\kern0pt}\isavar{x}\ \isactrlbold N{\isacharparenright}{\kern0pt}{\isacharsemicolon}{\kern0pt}\ {\isasymAnd}\isabound{{\isasymDelta}}\ \isabound{z}{\isachardot}{\kern0pt}\ {\isasymlbrakk}\isaconst{wfcW}\ {\isacharparenleft}{\kern0pt}\isaconst{wftx}\ \isavar{E}{\isacharparenright}{\kern0pt}\ \isabound{{\isasymDelta}}{\isacharsemicolon}{\kern0pt}\ {\isasymAnd}\isabound{{\isasymphi}}{\isachardot}{\kern0pt}\ \isaconst{prf{\isacharunderscore}{\kern0pt}derives{\isachardot}{\kern0pt}entails}\ {\isacharparenleft}{\kern0pt}\isaconst{sri{\isacharunderscore}{\kern0pt}host{\isachardot}{\kern0pt}sri{\isacharunderscore}{\kern0pt}derives}\ \isavar{E}\ \isavar{ar}\ \isavar{ante}\ {\isacharparenleft}{\kern0pt}\isaconst{sri{\isacharunderscore}{\kern0pt}tab{\isachardot}{\kern0pt}sgf{\isacharunderscore}{\kern0pt}gfix}\ \isavar{E}\ \isavar{ar}{\isacharparenright}{\kern0pt}\ \isavar{bnd}{\isacharparenright}{\kern0pt}\ \isavar{{\isasymGamma}}\ \isabound{{\isasymphi}}\ {\isasymLongrightarrow}\ \isaconst{prf{\isacharunderscore}{\kern0pt}derives{\isachardot}{\kern0pt}entails}\ {\isacharparenleft}{\kern0pt}\isaconst{sri{\isacharunderscore}{\kern0pt}host{\isachardot}{\kern0pt}sri{\isacharunderscore}{\kern0pt}derives}\ \isavar{E}\ \isavar{ar}\ \isavar{ante}\ {\isacharparenleft}{\kern0pt}\isaconst{sri{\isacharunderscore}{\kern0pt}tab{\isachardot}{\kern0pt}sgf{\isacharunderscore}{\kern0pt}gfix}\ \isavar{E}\ \isavar{ar}{\isacharparenright}{\kern0pt}\ \isavar{bnd}{\isacharparenright}{\kern0pt}\ \isabound{{\isasymDelta}}\ \isabound{{\isasymphi}}{\isacharsemicolon}{\kern0pt}\ \isaconst{wft}\ \isabound{z}{\isacharsemicolon}{\kern0pt}\ \isaconst{prf{\isacharunderscore}{\kern0pt}derives{\isachardot}{\kern0pt}entails}\ {\isacharparenleft}{\kern0pt}\isaconst{sri{\isacharunderscore}{\kern0pt}host{\isachardot}{\kern0pt}sri{\isacharunderscore}{\kern0pt}derives}\ \isavar{E}\ \isavar{ar}\ \isavar{ante}\ {\isacharparenleft}{\kern0pt}\isaconst{sri{\isacharunderscore}{\kern0pt}tab{\isachardot}{\kern0pt}sgf{\isacharunderscore}{\kern0pt}gfix}\ \isavar{E}\ \isavar{ar}{\isacharparenright}{\kern0pt}\ \isavar{bnd}{\isacharparenright}{\kern0pt}\ \isabound{{\isasymDelta}}\ {\isacharparenleft}{\kern0pt}\isabound{z}\ \isactrlbold N{\isacharparenright}{\kern0pt}{\isacharsemicolon}{\kern0pt}\ \isaconst{prf{\isacharunderscore}{\kern0pt}derives{\isachardot}{\kern0pt}entails}\ {\isacharparenleft}{\kern0pt}\isaconst{sri{\isacharunderscore}{\kern0pt}host{\isachardot}{\kern0pt}sri{\isacharunderscore}{\kern0pt}derives}\ \isavar{E}\ \isavar{ar}\ \isavar{ante}\ {\isacharparenleft}{\kern0pt}\isaconst{sri{\isacharunderscore}{\kern0pt}tab{\isachardot}{\kern0pt}sgf{\isacharunderscore}{\kern0pt}gfix}\ \isavar{E}\ \isavar{ar}{\isacharparenright}{\kern0pt}\ \isavar{bnd}{\isacharparenright}{\kern0pt}\ \isabound{{\isasymDelta}}\ {\isacharparenleft}{\kern0pt}\isaconst{gsub}\ {\isacharparenleft}{\kern0pt}\isactrlbold {\isasymlambda}\isavar{c}{\isacharparenright}{\kern0pt}\ \isabound{z}\ \isavar{Phi}{\isacharparenright}{\kern0pt}{\isasymrbrakk}\ {\isasymLongrightarrow}\ \isaconst{prf{\isacharunderscore}{\kern0pt}derives{\isachardot}{\kern0pt}entails}\ {\isacharparenleft}{\kern0pt}\isaconst{sri{\isacharunderscore}{\kern0pt}host{\isachardot}{\kern0pt}sri{\isacharunderscore}{\kern0pt}derives}\ \isavar{E}\ \isavar{ar}\ \isavar{ante}\ {\isacharparenleft}{\kern0pt}\isaconst{sri{\isacharunderscore}{\kern0pt}tab{\isachardot}{\kern0pt}sgf{\isacharunderscore}{\kern0pt}gfix}\ \isavar{E}\ \isavar{ar}{\isacharparenright}{\kern0pt}\ \isavar{bnd}{\isacharparenright}{\kern0pt}\ \isabound{{\isasymDelta}}\ {\isacharparenleft}{\kern0pt}\isaconst{bsub}\ \isabound{z}\ \isavar{c}{\isacharparenright}{\kern0pt}{\isasymrbrakk}\ {\isasymLongrightarrow}\ \isaconst{prf{\isacharunderscore}{\kern0pt}derives{\isachardot}{\kern0pt}entails}\ {\isacharparenleft}{\kern0pt}\isaconst{sri{\isacharunderscore}{\kern0pt}host{\isachardot}{\kern0pt}sri{\isacharunderscore}{\kern0pt}derives}\ \isavar{E}\ \isavar{ar}\ \isavar{ante}\ {\isacharparenleft}{\kern0pt}\isaconst{sri{\isacharunderscore}{\kern0pt}tab{\isachardot}{\kern0pt}sgf{\isacharunderscore}{\kern0pt}gfix}\ \isavar{E}\ \isavar{ar}{\isacharparenright}{\kern0pt}\ \isavar{bnd}{\isacharparenright}{\kern0pt}\ \isavar{{\isasymGamma}}\ {\isacharparenleft}{\kern0pt}\isaconst{bsub}\ \isavar{x}\ \isavar{c}{\isacharparenright}{\kern0pt}}%
}%
\SNIP{SIGA-Paper-Statements:context:c3x-chkD+1-0}{%
\isakeywordONE{context}\isamarkupfalse%
\ c{\isadigit{3}}x{\isacharunderscore}{\kern0pt}chkD%
}%
\SNIP{SIGA-Paper-Statements:thm:c3x-faithfulD+1-0}{%
\isakeywordONE{thm}\isamarkupfalse%
\ c{\isadigit{3}}x{\isacharunderscore}{\kern0pt}faithfulD%
\isanewline%
}%
\SNIP{SIGA-Paper-Statements:thm:c3x-faithfulD+1-1}{%
\isa{\isaconst{c{\isadigit{3}}x{\isacharunderscore}{\kern0pt}chkD}\ \isavar{slt}\ \isavar{sR}\ \isavar{E}\ \isavar{ar}\ \isavar{lv}\ \isavar{ante}\ \isavar{Dr}\ \isavar{Dt}\ {\isasymLongrightarrow}\ {\isacharparenleft}{\kern0pt}{\isasymemptyset}\ {\isasymturnstile}\ \isaconst{iChkD}\ \isavar{Dt}\ {\isacharparenleft}{\kern0pt}\isactrlbold n{\isasymlbrace}\isavar{P}{\isasymrbrace}{\isacharparenright}{\kern0pt}\ {\isacharparenleft}{\kern0pt}\isactrlbold n{\isasymlbrace}\isavar{c}{\isasymrbrace}{\isacharparenright}{\kern0pt}{\isacharparenright}{\kern0pt}\ {\isacharequal}{\kern0pt}\ \isaconst{prf{\isacharunderscore}{\kern0pt}derives{\isachardot}{\kern0pt}proves}\ \isavar{Dr}\ \isavar{P}\ {\isasymemptyset}\ \isavar{c}}%
}%
\SNIP{SIGA-Paper-Statements:context:sri-mor+1-0}{%
\isakeywordONE{context}\isamarkupfalse%
\ sri{\isacharunderscore}{\kern0pt}mor%
}%
\SNIP{SIGA-Paper-Statements:thm:sri-mor-entails+1-0}{%
\isakeywordONE{thm}\isamarkupfalse%
\ sri{\isacharunderscore}{\kern0pt}mor{\isacharunderscore}{\kern0pt}entails%
\isanewline%
}%
\SNIP{SIGA-Paper-Statements:thm:sri-mor-entails+1-1}{%
\isa{{\isasymlbrakk}\isaconst{sri{\isacharunderscore}{\kern0pt}mor}\ \isavar{slt}\ \isavar{sR}\ \isavar{E}\ \isavar{ar}\ \isavar{lv}\ \isavar{ante}\ \isavar{slt{\isacharprime}{\kern0pt}}\ \isavar{sR{\isacharprime}{\kern0pt}}\ \isavar{E{\isacharprime}{\kern0pt}}\ \isavar{ar{\isacharprime}{\kern0pt}}\ \isavar{lv{\isacharprime}{\kern0pt}}\ \isavar{ante{\isacharprime}{\kern0pt}}\ \isavar{{\isasymrho}}{\isacharsemicolon}{\kern0pt}\ \isaconst{prf{\isacharunderscore}{\kern0pt}derives{\isachardot}{\kern0pt}entails}\ {\isacharparenleft}{\kern0pt}\isaconst{sri{\isacharunderscore}{\kern0pt}host{\isachardot}{\kern0pt}sri{\isacharunderscore}{\kern0pt}derives}\ \isavar{E}\ \isavar{ar}\ \isavar{ante}\ {\isacharparenleft}{\kern0pt}\isaconst{sri{\isacharunderscore}{\kern0pt}tab{\isachardot}{\kern0pt}sgf{\isacharunderscore}{\kern0pt}gfix}\ \isavar{E}\ \isavar{ar}{\isacharparenright}{\kern0pt}\ {\isacharparenleft}{\kern0pt}{\isasymlambda}{\isacharunderscore}{\kern0pt}\ {\isacharunderscore}{\kern0pt}{\isachardot}{\kern0pt}\ {\isacharbrackleft}{\kern0pt}{\isacharbrackright}{\kern0pt}{\isacharparenright}{\kern0pt}{\isacharparenright}{\kern0pt}\ \isavar{{\isasymGamma}}\ \isavar{c}{\isasymrbrakk}\ {\isasymLongrightarrow}\ \isaconst{prf{\isacharunderscore}{\kern0pt}derives{\isachardot}{\kern0pt}entails}\ {\isacharparenleft}{\kern0pt}\isaconst{sri{\isacharunderscore}{\kern0pt}host{\isachardot}{\kern0pt}sri{\isacharunderscore}{\kern0pt}derives}\ \isavar{E{\isacharprime}{\kern0pt}}\ \isavar{ar{\isacharprime}{\kern0pt}}\ \isavar{ante{\isacharprime}{\kern0pt}}\ {\isacharparenleft}{\kern0pt}\isaconst{sri{\isacharunderscore}{\kern0pt}tab{\isachardot}{\kern0pt}sgf{\isacharunderscore}{\kern0pt}gfix}\ \isavar{E{\isacharprime}{\kern0pt}}\ \isavar{ar{\isacharprime}{\kern0pt}}{\isacharparenright}{\kern0pt}\ {\isacharparenleft}{\kern0pt}{\isasymlambda}{\isacharunderscore}{\kern0pt}\ {\isacharunderscore}{\kern0pt}{\isachardot}{\kern0pt}\ {\isacharbrackleft}{\kern0pt}{\isacharbrackright}{\kern0pt}{\isacharparenright}{\kern0pt}{\isacharparenright}{\kern0pt}\ {\isacharparenleft}{\kern0pt}\isaconst{rku{\isacharunderscore}{\kern0pt}ren}\ \isavar{{\isasymrho}}\ {\isacharbar}{\kern0pt}{\isacharbackquote}{\kern0pt}{\isacharbar}{\kern0pt}\ \isavar{{\isasymGamma}}{\isacharparenright}{\kern0pt}\ {\isacharparenleft}{\kern0pt}\isaconst{rku{\isacharunderscore}{\kern0pt}ren}\ \isavar{{\isasymrho}}\ \isavar{c}{\isacharparenright}{\kern0pt}}%
}%
\SNIP{SIGA-Paper-Statements:context:sgq-lkf+1-0}{%
\isakeywordONE{context}\isamarkupfalse%
\ sgq{\isacharunderscore}{\kern0pt}lkf%
}%
\SNIP{SIGA-Paper-Statements:thm:sgq-acc-all-lk+1-0}{%
\isakeywordONE{thm}\isamarkupfalse%
\ sgq{\isacharunderscore}{\kern0pt}acc{\isacharunderscore}{\kern0pt}all{\isacharunderscore}{\kern0pt}lk%
\isanewline%
}%
\SNIP{SIGA-Paper-Statements:thm:sgq-acc-all-lk+1-1}{%
\isa{\isaconst{sgq{\isacharunderscore}{\kern0pt}lkf}\ \isavar{slt}\ \isavar{sR}\ \isavar{E}\ \isavar{ar}\ \isavar{lv}\ \isavar{ante}\ \isavar{K}\ \isavar{KD}\ \isavar{KP}\ \isavar{KL}\ {\isasymLongrightarrow}\ \isaconst{prf{\isacharunderscore}{\kern0pt}derives{\isachardot}{\kern0pt}entails}\ {\isacharparenleft}{\kern0pt}\isaconst{sri{\isacharunderscore}{\kern0pt}host{\isachardot}{\kern0pt}sri{\isacharunderscore}{\kern0pt}derives}\ \isavar{E}\ \isavar{ar}\ \isavar{ante}\ {\isacharparenleft}{\kern0pt}\isaconst{sri{\isacharunderscore}{\kern0pt}tab{\isachardot}{\kern0pt}sgf{\isacharunderscore}{\kern0pt}gfix}\ \isavar{E}\ \isavar{ar}{\isacharparenright}{\kern0pt}\ {\isacharparenleft}{\kern0pt}{\isasymlambda}{\isacharunderscore}{\kern0pt}\ {\isacharunderscore}{\kern0pt}{\isachardot}{\kern0pt}\ {\isacharbrackleft}{\kern0pt}{\isacharbrackright}{\kern0pt}{\isacharparenright}{\kern0pt}{\isacharparenright}{\kern0pt}\ {\isasymemptyset}\ {\isacharparenleft}{\kern0pt}\isactrlbold A\ \isactrlbold {\isasymcdot}\ {\isacharparenleft}{\kern0pt}\isactrlbold {\isasymlambda}\isaconst{sri{\isacharunderscore}{\kern0pt}acc}\ {\isacharparenleft}{\kern0pt}\isaconst{pkR}\ {\isacharparenleft}{\kern0pt}\isaconst{pjLtIdx}\ \isaconst{otqVIdx}\ \isaconst{otq{\isadigit{3}}Idx}{\isacharparenright}{\kern0pt}{\isacharparenright}{\kern0pt}\ \isactrlbold {\isasymcdot}\ \isactrlbold v\isactrlsub {\isadigit{0}}{\isacharparenright}{\kern0pt}{\isacharparenright}{\kern0pt}}%
}%
\SNIP{SIGA-Paper-Statements:context:scl-ex+1-0}{%
\isakeywordONE{context}\isamarkupfalse%
\ scl{\isacharunderscore}{\kern0pt}ex%
}%
\SNIP{SIGA-Paper-Statements:thm:scl-ex-sgl-ex+1-0}{%
\isakeywordONE{thm}\isamarkupfalse%
\ scl{\isacharunderscore}{\kern0pt}ex{\isacharunderscore}{\kern0pt}sgl{\isacharunderscore}{\kern0pt}ex%
\isanewline%
}%
\SNIP{SIGA-Paper-Statements:thm:scl-ex-sgl-ex+1-1}{%
\isa{\isaconst{scl{\isacharunderscore}{\kern0pt}ex}\ \isavar{slt}\ \isavar{sR}\ \isavar{E}\ \isavar{ar}\ \isavar{lv}\ \isavar{ante}\ \isavar{K}\ \isavar{KP}\ {\isasymLongrightarrow}\ \isaconst{sgl{\isacharunderscore}{\kern0pt}ex}\ \isavar{slt}\ \isavar{sR}\ \isavar{E}\ \isavar{ar}\ \isavar{lv}\ \isavar{ante}\ \isavar{K}\ \isavar{KP}}%
}%
\SNIP{SIGA-Paper-Statements:context:scl-fin+1-0}{%
\isakeywordONE{context}\isamarkupfalse%
\ scl{\isacharunderscore}{\kern0pt}fin%
}%
\SNIP{SIGA-Paper-Statements:thm:scl-fin-sgl-fin+1-0}{%
\isakeywordONE{thm}\isamarkupfalse%
\ scl{\isacharunderscore}{\kern0pt}fin{\isacharunderscore}{\kern0pt}sgl{\isacharunderscore}{\kern0pt}fin%
\isanewline%
}%
\SNIP{SIGA-Paper-Statements:thm:scl-fin-sgl-fin+1-1}{%
\isa{\isaconst{scl{\isacharunderscore}{\kern0pt}fin}\ \isavar{slt}\ \isavar{sR}\ \isavar{E}\ \isavar{ar}\ \isavar{lv}\ \isavar{ante}\ \isavar{K}\ \isavar{KP}\ \isavar{KD}\ \isavar{KL}\ {\isasymLongrightarrow}\ \isaconst{sgl{\isacharunderscore}{\kern0pt}fin}\ \isavar{slt}\ \isavar{sR}\ \isavar{E}\ \isavar{ar}\ \isavar{lv}\ \isavar{ante}\ \isavar{K}\ \isavar{KP}\ \isavar{KD}\ \isavar{KL}}%
}%
\SNIP{SIGA-Paper-Statements:context:sgb-ex+3-0}{%
\isakeywordONE{context}\isamarkupfalse%
\ sgb{\isacharunderscore}{\kern0pt}ex%
}%
\SNIP{SIGA-Paper-Statements:thm:sgb-m-all+1-0}{%
\isakeywordONE{thm}\isamarkupfalse%
\ sgb{\isacharunderscore}{\kern0pt}m{\isacharunderscore}{\kern0pt}all%
\isanewline%
}%
\SNIP{SIGA-Paper-Statements:thm:sgb-m-all+1-1}{%
\isa{{\isasymlbrakk}\isaconst{sgb{\isacharunderscore}{\kern0pt}ex}\ \isavar{slt}\ \isavar{sR}\ \isavar{E}\ \isavar{ar}\ \isavar{lv}\ \isavar{ante}\ \isavar{kA}\ \isavar{kR}{\isacharsemicolon}{\kern0pt}\ \isaconst{wfcW}\ {\isacharparenleft}{\kern0pt}\isaconst{wftx}\ \isavar{E}{\isacharparenright}{\kern0pt}\ \isavar{{\isasymGamma}}{\isacharsemicolon}{\kern0pt}\ \isaconst{sri{\isacharunderscore}{\kern0pt}host{\isachardot}{\kern0pt}sgv{\isacharunderscore}{\kern0pt}entR}\ \isavar{E}\ \isavar{ar}\ \isavar{ante}\ {\isacharparenleft}{\kern0pt}\isaconst{sri{\isacharunderscore}{\kern0pt}tab{\isachardot}{\kern0pt}sgf{\isacharunderscore}{\kern0pt}gfix}\ \isavar{E}\ \isavar{ar}{\isacharparenright}{\kern0pt}\ {\isacharparenleft}{\kern0pt}{\isasymlambda}{\isacharunderscore}{\kern0pt}\ {\isacharunderscore}{\kern0pt}{\isachardot}{\kern0pt}\ {\isacharbrackleft}{\kern0pt}{\isacharbrackright}{\kern0pt}{\isacharparenright}{\kern0pt}\ \isavar{{\isasymGamma}}\ {\isacharparenleft}{\kern0pt}\isavar{y}\ \isactrlbold N{\isacharparenright}{\kern0pt}{\isacharsemicolon}{\kern0pt}\ \isaconst{sri{\isacharunderscore}{\kern0pt}host{\isachardot}{\kern0pt}sgv{\isacharunderscore}{\kern0pt}entR}\ \isavar{E}\ \isavar{ar}\ \isavar{ante}\ {\isacharparenleft}{\kern0pt}\isaconst{sri{\isacharunderscore}{\kern0pt}tab{\isachardot}{\kern0pt}sgf{\isacharunderscore}{\kern0pt}gfix}\ \isavar{E}\ \isavar{ar}{\isacharparenright}{\kern0pt}\ {\isacharparenleft}{\kern0pt}{\isasymlambda}{\isacharunderscore}{\kern0pt}\ {\isacharunderscore}{\kern0pt}{\isachardot}{\kern0pt}\ {\isacharbrackleft}{\kern0pt}{\isacharbrackright}{\kern0pt}{\isacharparenright}{\kern0pt}\ \isavar{{\isasymGamma}}\ {\isacharparenleft}{\kern0pt}\isaconst{CanBT}\ \isavar{y}\ \isactrlbold {\isacharequal}{\kern0pt}\ \isavar{y}{\isacharparenright}{\kern0pt}{\isacharsemicolon}{\kern0pt}\ \isaconst{sri{\isacharunderscore}{\kern0pt}host{\isachardot}{\kern0pt}sgv{\isacharunderscore}{\kern0pt}entR}\ \isavar{E}\ \isavar{ar}\ \isavar{ante}\ {\isacharparenleft}{\kern0pt}\isaconst{sri{\isacharunderscore}{\kern0pt}tab{\isachardot}{\kern0pt}sgf{\isacharunderscore}{\kern0pt}gfix}\ \isavar{E}\ \isavar{ar}{\isacharparenright}{\kern0pt}\ {\isacharparenleft}{\kern0pt}{\isasymlambda}{\isacharunderscore}{\kern0pt}\ {\isacharunderscore}{\kern0pt}{\isachardot}{\kern0pt}\ {\isacharbrackleft}{\kern0pt}{\isacharbrackright}{\kern0pt}{\isacharparenright}{\kern0pt}\ \isavar{{\isasymGamma}}\ {\isacharparenleft}{\kern0pt}\isactrlbold {\isasymnot}\isaconst{cmp}\ \isaconst{prBV}\ \isactrlbold {\isasymcdot}\ \isavar{y}\ \isactrlbold {\isasymcdot}\ \isactrlbold {\isadigit{0}}\ \isactrlbold {\isacharequal}{\kern0pt}\ \isactrlbold {\isadigit{0}}{\isacharparenright}{\kern0pt}{\isasymrbrakk}\ {\isasymLongrightarrow}\ \isaconst{sri{\isacharunderscore}{\kern0pt}host{\isachardot}{\kern0pt}sgv{\isacharunderscore}{\kern0pt}entR}\ \isavar{E}\ \isavar{ar}\ \isavar{ante}\ {\isacharparenleft}{\kern0pt}\isaconst{sri{\isacharunderscore}{\kern0pt}tab{\isachardot}{\kern0pt}sgf{\isacharunderscore}{\kern0pt}gfix}\ \isavar{E}\ \isavar{ar}{\isacharparenright}{\kern0pt}\ {\isacharparenleft}{\kern0pt}{\isasymlambda}{\isacharunderscore}{\kern0pt}\ {\isacharunderscore}{\kern0pt}{\isachardot}{\kern0pt}\ {\isacharbrackleft}{\kern0pt}{\isacharbrackright}{\kern0pt}{\isacharparenright}{\kern0pt}\ \isavar{{\isasymGamma}}\ {\isacharparenleft}{\kern0pt}\isaconst{bAcc}\ \isactrlbold {\isasymcdot}\ {\isacharparenleft}{\kern0pt}\isaconst{cmp}\ \isaconst{prKm}\ \isactrlbold {\isasymcdot}\ \isavar{y}\ \isactrlbold {\isasymcdot}\ \isactrlbold {\isadigit{0}}{\isacharparenright}{\kern0pt}{\isacharparenright}{\kern0pt}}%
}%
\SNIP{SIGA-Paper-Statements:thm:sgb-TI+1-0}{%
\isakeywordONE{thm}\isamarkupfalse%
\ sgb{\isacharunderscore}{\kern0pt}TI%
\isanewline%
}%
\SNIP{SIGA-Paper-Statements:thm:sgb-TI+1-1}{%
\isa{{\isasymlbrakk}\isaconst{sgb{\isacharunderscore}{\kern0pt}ex}\ \isavar{slt}\ \isavar{sR}\ \isavar{E}\ \isavar{ar}\ \isavar{lv}\ \isavar{ante}\ \isavar{kA}\ \isavar{kR}{\isacharsemicolon}{\kern0pt}\ \isaconst{wfcW}\ {\isacharparenleft}{\kern0pt}\isaconst{wftx}\ \isavar{E}{\isacharparenright}{\kern0pt}\ \isavar{{\isasymGamma}}{\isacharsemicolon}{\kern0pt}\ \isaconst{wftx}\ \isavar{E}\ \isavar{c}{\isacharsemicolon}{\kern0pt}\ \isaconst{prf{\isacharunderscore}{\kern0pt}derives{\isachardot}{\kern0pt}entails}\ {\isacharparenleft}{\kern0pt}\isaconst{sri{\isacharunderscore}{\kern0pt}host{\isachardot}{\kern0pt}sri{\isacharunderscore}{\kern0pt}derives}\ \isavar{E}\ \isavar{ar}\ \isavar{ante}\ {\isacharparenleft}{\kern0pt}\isaconst{sri{\isacharunderscore}{\kern0pt}tab{\isachardot}{\kern0pt}sgf{\isacharunderscore}{\kern0pt}gfix}\ \isavar{E}\ \isavar{ar}{\isacharparenright}{\kern0pt}\ {\isacharparenleft}{\kern0pt}{\isasymlambda}{\isacharunderscore}{\kern0pt}\ {\isacharunderscore}{\kern0pt}{\isachardot}{\kern0pt}\ {\isacharbrackleft}{\kern0pt}{\isacharbrackright}{\kern0pt}{\isacharparenright}{\kern0pt}{\isacharparenright}{\kern0pt}\ \isavar{{\isasymGamma}}\ {\isacharparenleft}{\kern0pt}\isaconst{sgf{\isacharunderscore}{\kern0pt}Gfix}\ {\isacharparenleft}{\kern0pt}\isaconst{sgf{\isacharunderscore}{\kern0pt}ex{\isachardot}{\kern0pt}sgf{\isacharunderscore}{\kern0pt}accPhi}\ \isavar{kR}{\isacharparenright}{\kern0pt}\ \isactrlbold {\isasymcdot}\ \isavar{x}{\isacharparenright}{\kern0pt}{\isacharsemicolon}{\kern0pt}\ \isaconst{sri{\isacharunderscore}{\kern0pt}host{\isachardot}{\kern0pt}sgv{\isacharunderscore}{\kern0pt}entR}\ \isavar{E}\ \isavar{ar}\ \isavar{ante}\ {\isacharparenleft}{\kern0pt}\isaconst{sri{\isacharunderscore}{\kern0pt}tab{\isachardot}{\kern0pt}sgf{\isacharunderscore}{\kern0pt}gfix}\ \isavar{E}\ \isavar{ar}{\isacharparenright}{\kern0pt}\ {\isacharparenleft}{\kern0pt}{\isasymlambda}{\isacharunderscore}{\kern0pt}\ {\isacharunderscore}{\kern0pt}{\isachardot}{\kern0pt}\ {\isacharbrackleft}{\kern0pt}{\isacharbrackright}{\kern0pt}{\isacharparenright}{\kern0pt}\ \isavar{{\isasymGamma}}\ {\isacharparenleft}{\kern0pt}\isavar{x}\ \isactrlbold N{\isacharparenright}{\kern0pt}{\isacharsemicolon}{\kern0pt}\ {\isasymAnd}\isabound{{\isasymDelta}}\ \isabound{z}{\isachardot}{\kern0pt}\ {\isasymlbrakk}\isaconst{wfcW}\ {\isacharparenleft}{\kern0pt}\isaconst{wftx}\ \isavar{E}{\isacharparenright}{\kern0pt}\ \isabound{{\isasymDelta}}{\isacharsemicolon}{\kern0pt}\ \isaconst{sgf{\isacharunderscore}{\kern0pt}hostG{\isachardot}{\kern0pt}sgv{\isacharunderscore}{\kern0pt}ext}\ \isavar{E}\ \isavar{ar}\ \isavar{ante}\ {\isacharparenleft}{\kern0pt}\isaconst{sri{\isacharunderscore}{\kern0pt}tab{\isachardot}{\kern0pt}sgf{\isacharunderscore}{\kern0pt}gfix}\ \isavar{E}\ \isavar{ar}{\isacharparenright}{\kern0pt}\ {\isacharparenleft}{\kern0pt}{\isasymlambda}{\isacharunderscore}{\kern0pt}\ {\isacharunderscore}{\kern0pt}{\isachardot}{\kern0pt}\ {\isacharbrackleft}{\kern0pt}{\isacharbrackright}{\kern0pt}{\isacharparenright}{\kern0pt}\ \isavar{{\isasymGamma}}\ \isabound{{\isasymDelta}}{\isacharsemicolon}{\kern0pt}\ \isaconst{sri{\isacharunderscore}{\kern0pt}host{\isachardot}{\kern0pt}sgv{\isacharunderscore}{\kern0pt}entR}\ \isavar{E}\ \isavar{ar}\ \isavar{ante}\ {\isacharparenleft}{\kern0pt}\isaconst{sri{\isacharunderscore}{\kern0pt}tab{\isachardot}{\kern0pt}sgf{\isacharunderscore}{\kern0pt}gfix}\ \isavar{E}\ \isavar{ar}{\isacharparenright}{\kern0pt}\ {\isacharparenleft}{\kern0pt}{\isasymlambda}{\isacharunderscore}{\kern0pt}\ {\isacharunderscore}{\kern0pt}{\isachardot}{\kern0pt}\ {\isacharbrackleft}{\kern0pt}{\isacharbrackright}{\kern0pt}{\isacharparenright}{\kern0pt}\ \isabound{{\isasymDelta}}\ {\isacharparenleft}{\kern0pt}\isabound{z}\ \isactrlbold N{\isacharparenright}{\kern0pt}{\isacharsemicolon}{\kern0pt}\ \isaconst{prf{\isacharunderscore}{\kern0pt}derives{\isachardot}{\kern0pt}entails}\ {\isacharparenleft}{\kern0pt}\isaconst{sri{\isacharunderscore}{\kern0pt}host{\isachardot}{\kern0pt}sri{\isacharunderscore}{\kern0pt}derives}\ \isavar{E}\ \isavar{ar}\ \isavar{ante}\ {\isacharparenleft}{\kern0pt}\isaconst{sri{\isacharunderscore}{\kern0pt}tab{\isachardot}{\kern0pt}sgf{\isacharunderscore}{\kern0pt}gfix}\ \isavar{E}\ \isavar{ar}{\isacharparenright}{\kern0pt}\ {\isacharparenleft}{\kern0pt}{\isasymlambda}{\isacharunderscore}{\kern0pt}\ {\isacharunderscore}{\kern0pt}{\isachardot}{\kern0pt}\ {\isacharbrackleft}{\kern0pt}{\isacharbrackright}{\kern0pt}{\isacharparenright}{\kern0pt}{\isacharparenright}{\kern0pt}\ \isabound{{\isasymDelta}}\ {\isacharparenleft}{\kern0pt}\isaconst{sgf{\isacharunderscore}{\kern0pt}ex{\isachardot}{\kern0pt}sgf{\isacharunderscore}{\kern0pt}accBd}\ \isavar{kR}\ \isabound{z}\ {\isacharparenleft}{\kern0pt}\isactrlbold {\isasymlambda}\isavar{c}{\isacharparenright}{\kern0pt}{\isacharparenright}{\kern0pt}{\isasymrbrakk}\ {\isasymLongrightarrow}\ \isaconst{prf{\isacharunderscore}{\kern0pt}derives{\isachardot}{\kern0pt}entails}\ {\isacharparenleft}{\kern0pt}\isaconst{sri{\isacharunderscore}{\kern0pt}host{\isachardot}{\kern0pt}sri{\isacharunderscore}{\kern0pt}derives}\ \isavar{E}\ \isavar{ar}\ \isavar{ante}\ {\isacharparenleft}{\kern0pt}\isaconst{sri{\isacharunderscore}{\kern0pt}tab{\isachardot}{\kern0pt}sgf{\isacharunderscore}{\kern0pt}gfix}\ \isavar{E}\ \isavar{ar}{\isacharparenright}{\kern0pt}\ {\isacharparenleft}{\kern0pt}{\isasymlambda}{\isacharunderscore}{\kern0pt}\ {\isacharunderscore}{\kern0pt}{\isachardot}{\kern0pt}\ {\isacharbrackleft}{\kern0pt}{\isacharbrackright}{\kern0pt}{\isacharparenright}{\kern0pt}{\isacharparenright}{\kern0pt}\ \isabound{{\isasymDelta}}\ {\isacharparenleft}{\kern0pt}\isaconst{bsub}\ \isabound{z}\ \isavar{c}{\isacharparenright}{\kern0pt}{\isasymrbrakk}\ {\isasymLongrightarrow}\ \isaconst{prf{\isacharunderscore}{\kern0pt}derives{\isachardot}{\kern0pt}entails}\ {\isacharparenleft}{\kern0pt}\isaconst{sri{\isacharunderscore}{\kern0pt}host{\isachardot}{\kern0pt}sri{\isacharunderscore}{\kern0pt}derives}\ \isavar{E}\ \isavar{ar}\ \isavar{ante}\ {\isacharparenleft}{\kern0pt}\isaconst{sri{\isacharunderscore}{\kern0pt}tab{\isachardot}{\kern0pt}sgf{\isacharunderscore}{\kern0pt}gfix}\ \isavar{E}\ \isavar{ar}{\isacharparenright}{\kern0pt}\ {\isacharparenleft}{\kern0pt}{\isasymlambda}{\isacharunderscore}{\kern0pt}\ {\isacharunderscore}{\kern0pt}{\isachardot}{\kern0pt}\ {\isacharbrackleft}{\kern0pt}{\isacharbrackright}{\kern0pt}{\isacharparenright}{\kern0pt}{\isacharparenright}{\kern0pt}\ \isavar{{\isasymGamma}}\ {\isacharparenleft}{\kern0pt}\isaconst{bsub}\ \isavar{x}\ \isavar{c}{\isacharparenright}{\kern0pt}}%
}%
\SNIP{SIGA-Paper-Statements:thm:sgb-IH+1-0}{%
\isakeywordONE{thm}\isamarkupfalse%
\ sgb{\isacharunderscore}{\kern0pt}IH%
\isanewline%
}%
\SNIP{SIGA-Paper-Statements:thm:sgb-IH+1-1}{%
\isa{{\isasymlbrakk}\isaconst{sgb{\isacharunderscore}{\kern0pt}ex}\ \isavar{slt}\ \isavar{sR}\ \isavar{E}\ \isavar{ar}\ \isavar{lv}\ \isavar{ante}\ \isavar{kA}\ \isavar{kR}{\isacharsemicolon}{\kern0pt}\ \isaconst{prf{\isacharunderscore}{\kern0pt}derives{\isachardot}{\kern0pt}entails}\ {\isacharparenleft}{\kern0pt}\isaconst{sri{\isacharunderscore}{\kern0pt}host{\isachardot}{\kern0pt}sri{\isacharunderscore}{\kern0pt}derives}\ \isavar{E}\ \isavar{ar}\ \isavar{ante}\ {\isacharparenleft}{\kern0pt}\isaconst{sri{\isacharunderscore}{\kern0pt}tab{\isachardot}{\kern0pt}sgf{\isacharunderscore}{\kern0pt}gfix}\ \isavar{E}\ \isavar{ar}{\isacharparenright}{\kern0pt}\ {\isacharparenleft}{\kern0pt}{\isasymlambda}{\isacharunderscore}{\kern0pt}\ {\isacharunderscore}{\kern0pt}{\isachardot}{\kern0pt}\ {\isacharbrackleft}{\kern0pt}{\isacharbrackright}{\kern0pt}{\isacharparenright}{\kern0pt}{\isacharparenright}{\kern0pt}\ \isavar{{\isasymDelta}}\ {\isacharparenleft}{\kern0pt}\isaconst{sgf{\isacharunderscore}{\kern0pt}ex{\isachardot}{\kern0pt}sgf{\isacharunderscore}{\kern0pt}accBd}\ \isavar{kR}\ \isavar{z}\ {\isacharparenleft}{\kern0pt}\isactrlbold {\isasymlambda}\isavar{c}{\isacharparenright}{\kern0pt}{\isacharparenright}{\kern0pt}{\isacharsemicolon}{\kern0pt}\ \isaconst{sri{\isacharunderscore}{\kern0pt}host{\isachardot}{\kern0pt}sgv{\isacharunderscore}{\kern0pt}entR}\ \isavar{E}\ \isavar{ar}\ \isavar{ante}\ {\isacharparenleft}{\kern0pt}\isaconst{sri{\isacharunderscore}{\kern0pt}tab{\isachardot}{\kern0pt}sgf{\isacharunderscore}{\kern0pt}gfix}\ \isavar{E}\ \isavar{ar}{\isacharparenright}{\kern0pt}\ {\isacharparenleft}{\kern0pt}{\isasymlambda}{\isacharunderscore}{\kern0pt}\ {\isacharunderscore}{\kern0pt}{\isachardot}{\kern0pt}\ {\isacharbrackleft}{\kern0pt}{\isacharbrackright}{\kern0pt}{\isacharparenright}{\kern0pt}\ \isavar{{\isasymDelta}}\ {\isacharparenleft}{\kern0pt}\isavar{j}\ \isactrlbold N{\isacharparenright}{\kern0pt}{\isacharsemicolon}{\kern0pt}\ \isaconst{sri{\isacharunderscore}{\kern0pt}host{\isachardot}{\kern0pt}sgv{\isacharunderscore}{\kern0pt}entR}\ \isavar{E}\ \isavar{ar}\ \isavar{ante}\ {\isacharparenleft}{\kern0pt}\isaconst{sri{\isacharunderscore}{\kern0pt}tab{\isachardot}{\kern0pt}sgf{\isacharunderscore}{\kern0pt}gfix}\ \isavar{E}\ \isavar{ar}{\isacharparenright}{\kern0pt}\ {\isacharparenleft}{\kern0pt}{\isasymlambda}{\isacharunderscore}{\kern0pt}\ {\isacharunderscore}{\kern0pt}{\isachardot}{\kern0pt}\ {\isacharbrackleft}{\kern0pt}{\isacharbrackright}{\kern0pt}{\isacharparenright}{\kern0pt}\ \isavar{{\isasymDelta}}\ {\isacharparenleft}{\kern0pt}\isaconst{bR{\isadigit{1}}}\ \isactrlbold {\isasymcdot}\ \isavar{j}\ \isactrlbold {\isasymcdot}\ \isavar{z}{\isacharparenright}{\kern0pt}{\isasymrbrakk}\ {\isasymLongrightarrow}\ \isaconst{prf{\isacharunderscore}{\kern0pt}derives{\isachardot}{\kern0pt}entails}\ {\isacharparenleft}{\kern0pt}\isaconst{sri{\isacharunderscore}{\kern0pt}host{\isachardot}{\kern0pt}sri{\isacharunderscore}{\kern0pt}derives}\ \isavar{E}\ \isavar{ar}\ \isavar{ante}\ {\isacharparenleft}{\kern0pt}\isaconst{sri{\isacharunderscore}{\kern0pt}tab{\isachardot}{\kern0pt}sgf{\isacharunderscore}{\kern0pt}gfix}\ \isavar{E}\ \isavar{ar}{\isacharparenright}{\kern0pt}\ {\isacharparenleft}{\kern0pt}{\isasymlambda}{\isacharunderscore}{\kern0pt}\ {\isacharunderscore}{\kern0pt}{\isachardot}{\kern0pt}\ {\isacharbrackleft}{\kern0pt}{\isacharbrackright}{\kern0pt}{\isacharparenright}{\kern0pt}{\isacharparenright}{\kern0pt}\ \isavar{{\isasymDelta}}\ {\isacharparenleft}{\kern0pt}\isaconst{bsub}\ \isavar{j}\ \isavar{c}{\isacharparenright}{\kern0pt}}%
}%
\SNIP{SIGA-Paper-Statements:context:sgf-host0+1-0}{%
\isakeywordONE{context}\isamarkupfalse%
\ sgf{\isacharunderscore}{\kern0pt}host{\isadigit{0}}%
}%
\SNIP{SIGA-Paper-Statements:thm:sgo-cTI+1-0}{%
\isakeywordONE{thm}\isamarkupfalse%
\ sgo{\isacharunderscore}{\kern0pt}cTI%
\isanewline%
}%
\SNIP{SIGA-Paper-Statements:thm:sgo-cTI+1-1}{%
\isa{{\isasymlbrakk}\isaconst{sgf{\isacharunderscore}{\kern0pt}host{\isadigit{0}}}\ \isavar{slt}\ \isavar{sR}\ \isavar{E}\ \isavar{ar}\ \isavar{lv}\ \isavar{ante}{\isacharsemicolon}{\kern0pt}\ \isavar{c}\ {\isasymin}\ \isavar{E}{\isacharsemicolon}{\kern0pt}\ \isavar{ar}\ \isavar{c}\ {\isacharequal}{\kern0pt}\ {\isadigit{2}}{\isacharsemicolon}{\kern0pt}\ \isaconst{wfcW}\ {\isacharparenleft}{\kern0pt}\isaconst{wftx}\ \isavar{E}{\isacharparenright}{\kern0pt}\ \isavar{{\isasymGamma}}{\isacharsemicolon}{\kern0pt}\ \isaconst{wftx}\ \isavar{E}\ \isavar{C}{\isacharsemicolon}{\kern0pt}\ \isaconst{prf{\isacharunderscore}{\kern0pt}derives{\isachardot}{\kern0pt}entails}\ {\isacharparenleft}{\kern0pt}\isaconst{sri{\isacharunderscore}{\kern0pt}host{\isachardot}{\kern0pt}sri{\isacharunderscore}{\kern0pt}derives}\ \isavar{E}\ \isavar{ar}\ \isavar{ante}\ {\isacharparenleft}{\kern0pt}\isaconst{sri{\isacharunderscore}{\kern0pt}tab{\isachardot}{\kern0pt}sgf{\isacharunderscore}{\kern0pt}gfix}\ \isavar{E}\ \isavar{ar}{\isacharparenright}{\kern0pt}\ {\isacharparenleft}{\kern0pt}{\isasymlambda}{\isacharunderscore}{\kern0pt}\ {\isacharunderscore}{\kern0pt}{\isachardot}{\kern0pt}\ {\isacharbrackleft}{\kern0pt}{\isacharbrackright}{\kern0pt}{\isacharparenright}{\kern0pt}{\isacharparenright}{\kern0pt}\ \isavar{{\isasymGamma}}\ {\isacharparenleft}{\kern0pt}\isaconst{sgo{\isacharunderscore}{\kern0pt}accW}\ \isavar{c}\ \isactrlbold {\isasymcdot}\ \isavar{x}{\isacharparenright}{\kern0pt}{\isacharsemicolon}{\kern0pt}\ \isaconst{sri{\isacharunderscore}{\kern0pt}host{\isachardot}{\kern0pt}sgv{\isacharunderscore}{\kern0pt}entR}\ \isavar{E}\ \isavar{ar}\ \isavar{ante}\ {\isacharparenleft}{\kern0pt}\isaconst{sri{\isacharunderscore}{\kern0pt}tab{\isachardot}{\kern0pt}sgf{\isacharunderscore}{\kern0pt}gfix}\ \isavar{E}\ \isavar{ar}{\isacharparenright}{\kern0pt}\ {\isacharparenleft}{\kern0pt}{\isasymlambda}{\isacharunderscore}{\kern0pt}\ {\isacharunderscore}{\kern0pt}{\isachardot}{\kern0pt}\ {\isacharbrackleft}{\kern0pt}{\isacharbrackright}{\kern0pt}{\isacharparenright}{\kern0pt}\ \isavar{{\isasymGamma}}\ {\isacharparenleft}{\kern0pt}\isavar{x}\ \isactrlbold N{\isacharparenright}{\kern0pt}{\isacharsemicolon}{\kern0pt}\ {\isasymAnd}\isabound{{\isasymDelta}}\ \isabound{z}{\isachardot}{\kern0pt}\ {\isasymlbrakk}\isaconst{wfcW}\ {\isacharparenleft}{\kern0pt}\isaconst{wftx}\ \isavar{E}{\isacharparenright}{\kern0pt}\ \isabound{{\isasymDelta}}{\isacharsemicolon}{\kern0pt}\ \isaconst{sgf{\isacharunderscore}{\kern0pt}hostG{\isachardot}{\kern0pt}sgv{\isacharunderscore}{\kern0pt}ext}\ \isavar{E}\ \isavar{ar}\ \isavar{ante}\ {\isacharparenleft}{\kern0pt}\isaconst{sri{\isacharunderscore}{\kern0pt}tab{\isachardot}{\kern0pt}sgf{\isacharunderscore}{\kern0pt}gfix}\ \isavar{E}\ \isavar{ar}{\isacharparenright}{\kern0pt}\ {\isacharparenleft}{\kern0pt}{\isasymlambda}{\isacharunderscore}{\kern0pt}\ {\isacharunderscore}{\kern0pt}{\isachardot}{\kern0pt}\ {\isacharbrackleft}{\kern0pt}{\isacharbrackright}{\kern0pt}{\isacharparenright}{\kern0pt}\ \isavar{{\isasymGamma}}\ \isabound{{\isasymDelta}}{\isacharsemicolon}{\kern0pt}\ \isaconst{sri{\isacharunderscore}{\kern0pt}host{\isachardot}{\kern0pt}sgv{\isacharunderscore}{\kern0pt}entR}\ \isavar{E}\ \isavar{ar}\ \isavar{ante}\ {\isacharparenleft}{\kern0pt}\isaconst{sri{\isacharunderscore}{\kern0pt}tab{\isachardot}{\kern0pt}sgf{\isacharunderscore}{\kern0pt}gfix}\ \isavar{E}\ \isavar{ar}{\isacharparenright}{\kern0pt}\ {\isacharparenleft}{\kern0pt}{\isasymlambda}{\isacharunderscore}{\kern0pt}\ {\isacharunderscore}{\kern0pt}{\isachardot}{\kern0pt}\ {\isacharbrackleft}{\kern0pt}{\isacharbrackright}{\kern0pt}{\isacharparenright}{\kern0pt}\ \isabound{{\isasymDelta}}\ {\isacharparenleft}{\kern0pt}\isabound{z}\ \isactrlbold N{\isacharparenright}{\kern0pt}{\isacharsemicolon}{\kern0pt}\ \isaconst{prf{\isacharunderscore}{\kern0pt}derives{\isachardot}{\kern0pt}entails}\ {\isacharparenleft}{\kern0pt}\isaconst{sri{\isacharunderscore}{\kern0pt}host{\isachardot}{\kern0pt}sri{\isacharunderscore}{\kern0pt}derives}\ \isavar{E}\ \isavar{ar}\ \isavar{ante}\ {\isacharparenleft}{\kern0pt}\isaconst{sri{\isacharunderscore}{\kern0pt}tab{\isachardot}{\kern0pt}sgf{\isacharunderscore}{\kern0pt}gfix}\ \isavar{E}\ \isavar{ar}{\isacharparenright}{\kern0pt}\ {\isacharparenleft}{\kern0pt}{\isasymlambda}{\isacharunderscore}{\kern0pt}\ {\isacharunderscore}{\kern0pt}{\isachardot}{\kern0pt}\ {\isacharbrackleft}{\kern0pt}{\isacharbrackright}{\kern0pt}{\isacharparenright}{\kern0pt}{\isacharparenright}{\kern0pt}\ \isabound{{\isasymDelta}}\ {\isacharparenleft}{\kern0pt}\isaconst{sgo{\isacharunderscore}{\kern0pt}Bd}\ \isavar{c}\ \isabound{z}\ {\isacharparenleft}{\kern0pt}\isactrlbold {\isasymlambda}\isavar{C}{\isacharparenright}{\kern0pt}{\isacharparenright}{\kern0pt}{\isasymrbrakk}\ {\isasymLongrightarrow}\ \isaconst{prf{\isacharunderscore}{\kern0pt}derives{\isachardot}{\kern0pt}entails}\ {\isacharparenleft}{\kern0pt}\isaconst{sri{\isacharunderscore}{\kern0pt}host{\isachardot}{\kern0pt}sri{\isacharunderscore}{\kern0pt}derives}\ \isavar{E}\ \isavar{ar}\ \isavar{ante}\ {\isacharparenleft}{\kern0pt}\isaconst{sri{\isacharunderscore}{\kern0pt}tab{\isachardot}{\kern0pt}sgf{\isacharunderscore}{\kern0pt}gfix}\ \isavar{E}\ \isavar{ar}{\isacharparenright}{\kern0pt}\ {\isacharparenleft}{\kern0pt}{\isasymlambda}{\isacharunderscore}{\kern0pt}\ {\isacharunderscore}{\kern0pt}{\isachardot}{\kern0pt}\ {\isacharbrackleft}{\kern0pt}{\isacharbrackright}{\kern0pt}{\isacharparenright}{\kern0pt}{\isacharparenright}{\kern0pt}\ \isabound{{\isasymDelta}}\ {\isacharparenleft}{\kern0pt}\isaconst{bsub}\ \isabound{z}\ \isavar{C}{\isacharparenright}{\kern0pt}{\isasymrbrakk}\ {\isasymLongrightarrow}\ \isaconst{prf{\isacharunderscore}{\kern0pt}derives{\isachardot}{\kern0pt}entails}\ {\isacharparenleft}{\kern0pt}\isaconst{sri{\isacharunderscore}{\kern0pt}host{\isachardot}{\kern0pt}sri{\isacharunderscore}{\kern0pt}derives}\ \isavar{E}\ \isavar{ar}\ \isavar{ante}\ {\isacharparenleft}{\kern0pt}\isaconst{sri{\isacharunderscore}{\kern0pt}tab{\isachardot}{\kern0pt}sgf{\isacharunderscore}{\kern0pt}gfix}\ \isavar{E}\ \isavar{ar}{\isacharparenright}{\kern0pt}\ {\isacharparenleft}{\kern0pt}{\isasymlambda}{\isacharunderscore}{\kern0pt}\ {\isacharunderscore}{\kern0pt}{\isachardot}{\kern0pt}\ {\isacharbrackleft}{\kern0pt}{\isacharbrackright}{\kern0pt}{\isacharparenright}{\kern0pt}{\isacharparenright}{\kern0pt}\ \isavar{{\isasymGamma}}\ {\isacharparenleft}{\kern0pt}\isaconst{bsub}\ \isavar{x}\ \isavar{C}{\isacharparenright}{\kern0pt}}%
}%
\SNIP{SIGA-Paper-Statements:thm:sgo-cIH+1-0}{%
\isakeywordONE{thm}\isamarkupfalse%
\ sgo{\isacharunderscore}{\kern0pt}cIH%
\isanewline%
}%
\SNIP{SIGA-Paper-Statements:thm:sgo-cIH+1-1}{%
\isa{{\isasymlbrakk}\isaconst{sgf{\isacharunderscore}{\kern0pt}host{\isadigit{0}}}\ \isavar{slt}\ \isavar{sR}\ \isavar{E}\ \isavar{ar}\ \isavar{lv}\ \isavar{ante}{\isacharsemicolon}{\kern0pt}\ \isavar{c}\ {\isasymin}\ \isavar{E}{\isacharsemicolon}{\kern0pt}\ \isavar{ar}\ \isavar{c}\ {\isacharequal}{\kern0pt}\ {\isadigit{2}}{\isacharsemicolon}{\kern0pt}\ \isaconst{prf{\isacharunderscore}{\kern0pt}derives{\isachardot}{\kern0pt}entails}\ {\isacharparenleft}{\kern0pt}\isaconst{sri{\isacharunderscore}{\kern0pt}host{\isachardot}{\kern0pt}sri{\isacharunderscore}{\kern0pt}derives}\ \isavar{E}\ \isavar{ar}\ \isavar{ante}\ {\isacharparenleft}{\kern0pt}\isaconst{sri{\isacharunderscore}{\kern0pt}tab{\isachardot}{\kern0pt}sgf{\isacharunderscore}{\kern0pt}gfix}\ \isavar{E}\ \isavar{ar}{\isacharparenright}{\kern0pt}\ {\isacharparenleft}{\kern0pt}{\isasymlambda}{\isacharunderscore}{\kern0pt}\ {\isacharunderscore}{\kern0pt}{\isachardot}{\kern0pt}\ {\isacharbrackleft}{\kern0pt}{\isacharbrackright}{\kern0pt}{\isacharparenright}{\kern0pt}{\isacharparenright}{\kern0pt}\ \isavar{{\isasymDelta}}\ {\isacharparenleft}{\kern0pt}\isaconst{sgo{\isacharunderscore}{\kern0pt}Bd}\ \isavar{c}\ \isavar{z}\ {\isacharparenleft}{\kern0pt}\isactrlbold {\isasymlambda}\isavar{C}{\isacharparenright}{\kern0pt}{\isacharparenright}{\kern0pt}{\isacharsemicolon}{\kern0pt}\ \isaconst{sri{\isacharunderscore}{\kern0pt}host{\isachardot}{\kern0pt}sgv{\isacharunderscore}{\kern0pt}entR}\ \isavar{E}\ \isavar{ar}\ \isavar{ante}\ {\isacharparenleft}{\kern0pt}\isaconst{sri{\isacharunderscore}{\kern0pt}tab{\isachardot}{\kern0pt}sgf{\isacharunderscore}{\kern0pt}gfix}\ \isavar{E}\ \isavar{ar}{\isacharparenright}{\kern0pt}\ {\isacharparenleft}{\kern0pt}{\isasymlambda}{\isacharunderscore}{\kern0pt}\ {\isacharunderscore}{\kern0pt}{\isachardot}{\kern0pt}\ {\isacharbrackleft}{\kern0pt}{\isacharbrackright}{\kern0pt}{\isacharparenright}{\kern0pt}\ \isavar{{\isasymDelta}}\ {\isacharparenleft}{\kern0pt}\isavar{j}\ \isactrlbold N{\isacharparenright}{\kern0pt}{\isacharsemicolon}{\kern0pt}\ \isaconst{prf{\isacharunderscore}{\kern0pt}derives{\isachardot}{\kern0pt}entails}\ {\isacharparenleft}{\kern0pt}\isaconst{sri{\isacharunderscore}{\kern0pt}host{\isachardot}{\kern0pt}sri{\isacharunderscore}{\kern0pt}derives}\ \isavar{E}\ \isavar{ar}\ \isavar{ante}\ {\isacharparenleft}{\kern0pt}\isaconst{sri{\isacharunderscore}{\kern0pt}tab{\isachardot}{\kern0pt}sgf{\isacharunderscore}{\kern0pt}gfix}\ \isavar{E}\ \isavar{ar}{\isacharparenright}{\kern0pt}\ {\isacharparenleft}{\kern0pt}{\isasymlambda}{\isacharunderscore}{\kern0pt}\ {\isacharunderscore}{\kern0pt}{\isachardot}{\kern0pt}\ {\isacharbrackleft}{\kern0pt}{\isacharbrackright}{\kern0pt}{\isacharparenright}{\kern0pt}{\isacharparenright}{\kern0pt}\ \isavar{{\isasymDelta}}\ {\isacharparenleft}{\kern0pt}\isavar{ante}\ \isavar{c}\ {\isacharbrackleft}{\kern0pt}\isavar{z}{\isacharcomma}{\kern0pt}\ \isavar{j}{\isacharbrackright}{\kern0pt}{\isacharparenright}{\kern0pt}{\isasymrbrakk}\ {\isasymLongrightarrow}\ \isaconst{prf{\isacharunderscore}{\kern0pt}derives{\isachardot}{\kern0pt}entails}\ {\isacharparenleft}{\kern0pt}\isaconst{sri{\isacharunderscore}{\kern0pt}host{\isachardot}{\kern0pt}sri{\isacharunderscore}{\kern0pt}derives}\ \isavar{E}\ \isavar{ar}\ \isavar{ante}\ {\isacharparenleft}{\kern0pt}\isaconst{sri{\isacharunderscore}{\kern0pt}tab{\isachardot}{\kern0pt}sgf{\isacharunderscore}{\kern0pt}gfix}\ \isavar{E}\ \isavar{ar}{\isacharparenright}{\kern0pt}\ {\isacharparenleft}{\kern0pt}{\isasymlambda}{\isacharunderscore}{\kern0pt}\ {\isacharunderscore}{\kern0pt}{\isachardot}{\kern0pt}\ {\isacharbrackleft}{\kern0pt}{\isacharbrackright}{\kern0pt}{\isacharparenright}{\kern0pt}{\isacharparenright}{\kern0pt}\ \isavar{{\isasymDelta}}\ {\isacharparenleft}{\kern0pt}\isaconst{bsub}\ \isavar{j}\ \isavar{C}{\isacharparenright}{\kern0pt}}%
}%
\SNIP{SIGA-Paper-Statements:context:sgl-k+1-0}{%
\isakeywordONE{context}\isamarkupfalse%
\ sgl{\isacharunderscore}{\kern0pt}k%
}%
\SNIP{SIGA-Paper-Statements:thm:sgl-WTI+1-0}{%
\isakeywordONE{thm}\isamarkupfalse%
\ sgl{\isacharunderscore}{\kern0pt}WTI%
\isanewline%
}%
\SNIP{SIGA-Paper-Statements:thm:sgl-WTI+1-1}{%
\isa{{\isasymlbrakk}\isaconst{sgl{\isacharunderscore}{\kern0pt}k}\ \isavar{slt}\ \isavar{sR}\ \isavar{E}\ \isavar{ar}\ \isavar{lv}\ \isavar{ante}\ \isavar{K}{\isacharsemicolon}{\kern0pt}\ \isaconst{wfcW}\ {\isacharparenleft}{\kern0pt}\isaconst{wftx}\ \isavar{E}{\isacharparenright}{\kern0pt}\ \isavar{{\isasymGamma}}{\isacharsemicolon}{\kern0pt}\ \isaconst{wftx}\ \isavar{E}\ \isavar{C}{\isacharsemicolon}{\kern0pt}\ \isaconst{prf{\isacharunderscore}{\kern0pt}derives{\isachardot}{\kern0pt}entails}\ {\isacharparenleft}{\kern0pt}\isaconst{sri{\isacharunderscore}{\kern0pt}host{\isachardot}{\kern0pt}sri{\isacharunderscore}{\kern0pt}derives}\ \isavar{E}\ \isavar{ar}\ \isavar{ante}\ {\isacharparenleft}{\kern0pt}\isaconst{sri{\isacharunderscore}{\kern0pt}tab{\isachardot}{\kern0pt}sgf{\isacharunderscore}{\kern0pt}gfix}\ \isavar{E}\ \isavar{ar}{\isacharparenright}{\kern0pt}\ {\isacharparenleft}{\kern0pt}{\isasymlambda}{\isacharunderscore}{\kern0pt}\ {\isacharunderscore}{\kern0pt}{\isachardot}{\kern0pt}\ {\isacharbrackleft}{\kern0pt}{\isacharbrackright}{\kern0pt}{\isacharparenright}{\kern0pt}{\isacharparenright}{\kern0pt}\ \isavar{{\isasymGamma}}\ {\isacharparenleft}{\kern0pt}\isaconst{sgl{\isacharunderscore}{\kern0pt}W}\ \isavar{K}\ \isavar{u}\ \isactrlbold {\isasymcdot}\ \isavar{x}{\isacharparenright}{\kern0pt}{\isacharsemicolon}{\kern0pt}\ \isaconst{sri{\isacharunderscore}{\kern0pt}host{\isachardot}{\kern0pt}sgv{\isacharunderscore}{\kern0pt}entR}\ \isavar{E}\ \isavar{ar}\ \isavar{ante}\ {\isacharparenleft}{\kern0pt}\isaconst{sri{\isacharunderscore}{\kern0pt}tab{\isachardot}{\kern0pt}sgf{\isacharunderscore}{\kern0pt}gfix}\ \isavar{E}\ \isavar{ar}{\isacharparenright}{\kern0pt}\ {\isacharparenleft}{\kern0pt}{\isasymlambda}{\isacharunderscore}{\kern0pt}\ {\isacharunderscore}{\kern0pt}{\isachardot}{\kern0pt}\ {\isacharbrackleft}{\kern0pt}{\isacharbrackright}{\kern0pt}{\isacharparenright}{\kern0pt}\ \isavar{{\isasymGamma}}\ {\isacharparenleft}{\kern0pt}\isavar{u}\ \isactrlbold N{\isacharparenright}{\kern0pt}{\isacharsemicolon}{\kern0pt}\ \isaconst{sri{\isacharunderscore}{\kern0pt}host{\isachardot}{\kern0pt}sgv{\isacharunderscore}{\kern0pt}entR}\ \isavar{E}\ \isavar{ar}\ \isavar{ante}\ {\isacharparenleft}{\kern0pt}\isaconst{sri{\isacharunderscore}{\kern0pt}tab{\isachardot}{\kern0pt}sgf{\isacharunderscore}{\kern0pt}gfix}\ \isavar{E}\ \isavar{ar}{\isacharparenright}{\kern0pt}\ {\isacharparenleft}{\kern0pt}{\isasymlambda}{\isacharunderscore}{\kern0pt}\ {\isacharunderscore}{\kern0pt}{\isachardot}{\kern0pt}\ {\isacharbrackleft}{\kern0pt}{\isacharbrackright}{\kern0pt}{\isacharparenright}{\kern0pt}\ \isavar{{\isasymGamma}}\ {\isacharparenleft}{\kern0pt}\isavar{x}\ \isactrlbold N{\isacharparenright}{\kern0pt}{\isacharsemicolon}{\kern0pt}\ {\isasymAnd}\isabound{{\isasymDelta}}\ \isabound{z}{\isachardot}{\kern0pt}\ {\isasymlbrakk}\isaconst{wfcW}\ {\isacharparenleft}{\kern0pt}\isaconst{wftx}\ \isavar{E}{\isacharparenright}{\kern0pt}\ \isabound{{\isasymDelta}}{\isacharsemicolon}{\kern0pt}\ \isaconst{sgf{\isacharunderscore}{\kern0pt}hostG{\isachardot}{\kern0pt}sgv{\isacharunderscore}{\kern0pt}ext}\ \isavar{E}\ \isavar{ar}\ \isavar{ante}\ {\isacharparenleft}{\kern0pt}\isaconst{sri{\isacharunderscore}{\kern0pt}tab{\isachardot}{\kern0pt}sgf{\isacharunderscore}{\kern0pt}gfix}\ \isavar{E}\ \isavar{ar}{\isacharparenright}{\kern0pt}\ {\isacharparenleft}{\kern0pt}{\isasymlambda}{\isacharunderscore}{\kern0pt}\ {\isacharunderscore}{\kern0pt}{\isachardot}{\kern0pt}\ {\isacharbrackleft}{\kern0pt}{\isacharbrackright}{\kern0pt}{\isacharparenright}{\kern0pt}\ \isavar{{\isasymGamma}}\ \isabound{{\isasymDelta}}{\isacharsemicolon}{\kern0pt}\ \isaconst{sri{\isacharunderscore}{\kern0pt}host{\isachardot}{\kern0pt}sgv{\isacharunderscore}{\kern0pt}entR}\ \isavar{E}\ \isavar{ar}\ \isavar{ante}\ {\isacharparenleft}{\kern0pt}\isaconst{sri{\isacharunderscore}{\kern0pt}tab{\isachardot}{\kern0pt}sgf{\isacharunderscore}{\kern0pt}gfix}\ \isavar{E}\ \isavar{ar}{\isacharparenright}{\kern0pt}\ {\isacharparenleft}{\kern0pt}{\isasymlambda}{\isacharunderscore}{\kern0pt}\ {\isacharunderscore}{\kern0pt}{\isachardot}{\kern0pt}\ {\isacharbrackleft}{\kern0pt}{\isacharbrackright}{\kern0pt}{\isacharparenright}{\kern0pt}\ \isabound{{\isasymDelta}}\ {\isacharparenleft}{\kern0pt}\isabound{z}\ \isactrlbold N{\isacharparenright}{\kern0pt}{\isacharsemicolon}{\kern0pt}\ \isaconst{prf{\isacharunderscore}{\kern0pt}derives{\isachardot}{\kern0pt}entails}\ {\isacharparenleft}{\kern0pt}\isaconst{sri{\isacharunderscore}{\kern0pt}host{\isachardot}{\kern0pt}sri{\isacharunderscore}{\kern0pt}derives}\ \isavar{E}\ \isavar{ar}\ \isavar{ante}\ {\isacharparenleft}{\kern0pt}\isaconst{sri{\isacharunderscore}{\kern0pt}tab{\isachardot}{\kern0pt}sgf{\isacharunderscore}{\kern0pt}gfix}\ \isavar{E}\ \isavar{ar}{\isacharparenright}{\kern0pt}\ {\isacharparenleft}{\kern0pt}{\isasymlambda}{\isacharunderscore}{\kern0pt}\ {\isacharunderscore}{\kern0pt}{\isachardot}{\kern0pt}\ {\isacharbrackleft}{\kern0pt}{\isacharbrackright}{\kern0pt}{\isacharparenright}{\kern0pt}{\isacharparenright}{\kern0pt}\ \isabound{{\isasymDelta}}\ {\isacharparenleft}{\kern0pt}\isaconst{sgl{\isacharunderscore}{\kern0pt}Rb}\ \isavar{K}\ \isavar{u}\ \isabound{z}\ {\isacharparenleft}{\kern0pt}\isactrlbold {\isasymlambda}\isavar{C}{\isacharparenright}{\kern0pt}{\isacharparenright}{\kern0pt}{\isasymrbrakk}\ {\isasymLongrightarrow}\ \isaconst{prf{\isacharunderscore}{\kern0pt}derives{\isachardot}{\kern0pt}entails}\ {\isacharparenleft}{\kern0pt}\isaconst{sri{\isacharunderscore}{\kern0pt}host{\isachardot}{\kern0pt}sri{\isacharunderscore}{\kern0pt}derives}\ \isavar{E}\ \isavar{ar}\ \isavar{ante}\ {\isacharparenleft}{\kern0pt}\isaconst{sri{\isacharunderscore}{\kern0pt}tab{\isachardot}{\kern0pt}sgf{\isacharunderscore}{\kern0pt}gfix}\ \isavar{E}\ \isavar{ar}{\isacharparenright}{\kern0pt}\ {\isacharparenleft}{\kern0pt}{\isasymlambda}{\isacharunderscore}{\kern0pt}\ {\isacharunderscore}{\kern0pt}{\isachardot}{\kern0pt}\ {\isacharbrackleft}{\kern0pt}{\isacharbrackright}{\kern0pt}{\isacharparenright}{\kern0pt}{\isacharparenright}{\kern0pt}\ \isabound{{\isasymDelta}}\ {\isacharparenleft}{\kern0pt}\isaconst{bsub}\ \isabound{z}\ \isavar{C}{\isacharparenright}{\kern0pt}{\isasymrbrakk}\ {\isasymLongrightarrow}\ \isaconst{prf{\isacharunderscore}{\kern0pt}derives{\isachardot}{\kern0pt}entails}\ {\isacharparenleft}{\kern0pt}\isaconst{sri{\isacharunderscore}{\kern0pt}host{\isachardot}{\kern0pt}sri{\isacharunderscore}{\kern0pt}derives}\ \isavar{E}\ \isavar{ar}\ \isavar{ante}\ {\isacharparenleft}{\kern0pt}\isaconst{sri{\isacharunderscore}{\kern0pt}tab{\isachardot}{\kern0pt}sgf{\isacharunderscore}{\kern0pt}gfix}\ \isavar{E}\ \isavar{ar}{\isacharparenright}{\kern0pt}\ {\isacharparenleft}{\kern0pt}{\isasymlambda}{\isacharunderscore}{\kern0pt}\ {\isacharunderscore}{\kern0pt}{\isachardot}{\kern0pt}\ {\isacharbrackleft}{\kern0pt}{\isacharbrackright}{\kern0pt}{\isacharparenright}{\kern0pt}{\isacharparenright}{\kern0pt}\ \isavar{{\isasymGamma}}\ {\isacharparenleft}{\kern0pt}\isaconst{bsub}\ \isavar{x}\ \isavar{C}{\isacharparenright}{\kern0pt}}%
}%
\SNIP{SIGA-Paper-Statements:thm:sgl-WIH+1-0}{%
\isakeywordONE{thm}\isamarkupfalse%
\ sgl{\isacharunderscore}{\kern0pt}WIH%
\isanewline%
}%
\SNIP{SIGA-Paper-Statements:thm:sgl-WIH+1-1}{%
\isa{{\isasymlbrakk}\isaconst{sgl{\isacharunderscore}{\kern0pt}k}\ \isavar{slt}\ \isavar{sR}\ \isavar{E}\ \isavar{ar}\ \isavar{lv}\ \isavar{ante}\ \isavar{K}{\isacharsemicolon}{\kern0pt}\ \isaconst{prf{\isacharunderscore}{\kern0pt}derives{\isachardot}{\kern0pt}entails}\ {\isacharparenleft}{\kern0pt}\isaconst{sri{\isacharunderscore}{\kern0pt}host{\isachardot}{\kern0pt}sri{\isacharunderscore}{\kern0pt}derives}\ \isavar{E}\ \isavar{ar}\ \isavar{ante}\ {\isacharparenleft}{\kern0pt}\isaconst{sri{\isacharunderscore}{\kern0pt}tab{\isachardot}{\kern0pt}sgf{\isacharunderscore}{\kern0pt}gfix}\ \isavar{E}\ \isavar{ar}{\isacharparenright}{\kern0pt}\ {\isacharparenleft}{\kern0pt}{\isasymlambda}{\isacharunderscore}{\kern0pt}\ {\isacharunderscore}{\kern0pt}{\isachardot}{\kern0pt}\ {\isacharbrackleft}{\kern0pt}{\isacharbrackright}{\kern0pt}{\isacharparenright}{\kern0pt}{\isacharparenright}{\kern0pt}\ \isavar{{\isasymDelta}}\ {\isacharparenleft}{\kern0pt}\isaconst{sgl{\isacharunderscore}{\kern0pt}Rb}\ \isavar{K}\ \isavar{u}\ \isavar{z}\ {\isacharparenleft}{\kern0pt}\isactrlbold {\isasymlambda}\isavar{C}{\isacharparenright}{\kern0pt}{\isacharparenright}{\kern0pt}{\isacharsemicolon}{\kern0pt}\ \isaconst{sri{\isacharunderscore}{\kern0pt}host{\isachardot}{\kern0pt}sgv{\isacharunderscore}{\kern0pt}entR}\ \isavar{E}\ \isavar{ar}\ \isavar{ante}\ {\isacharparenleft}{\kern0pt}\isaconst{sri{\isacharunderscore}{\kern0pt}tab{\isachardot}{\kern0pt}sgf{\isacharunderscore}{\kern0pt}gfix}\ \isavar{E}\ \isavar{ar}{\isacharparenright}{\kern0pt}\ {\isacharparenleft}{\kern0pt}{\isasymlambda}{\isacharunderscore}{\kern0pt}\ {\isacharunderscore}{\kern0pt}{\isachardot}{\kern0pt}\ {\isacharbrackleft}{\kern0pt}{\isacharbrackright}{\kern0pt}{\isacharparenright}{\kern0pt}\ \isavar{{\isasymDelta}}\ {\isacharparenleft}{\kern0pt}\isavar{j}\ \isactrlbold N{\isacharparenright}{\kern0pt}{\isacharsemicolon}{\kern0pt}\ \isaconst{prf{\isacharunderscore}{\kern0pt}derives{\isachardot}{\kern0pt}entails}\ {\isacharparenleft}{\kern0pt}\isaconst{sri{\isacharunderscore}{\kern0pt}host{\isachardot}{\kern0pt}sri{\isacharunderscore}{\kern0pt}derives}\ \isavar{E}\ \isavar{ar}\ \isavar{ante}\ {\isacharparenleft}{\kern0pt}\isaconst{sri{\isacharunderscore}{\kern0pt}tab{\isachardot}{\kern0pt}sgf{\isacharunderscore}{\kern0pt}gfix}\ \isavar{E}\ \isavar{ar}{\isacharparenright}{\kern0pt}\ {\isacharparenleft}{\kern0pt}{\isasymlambda}{\isacharunderscore}{\kern0pt}\ {\isacharunderscore}{\kern0pt}{\isachardot}{\kern0pt}\ {\isacharbrackleft}{\kern0pt}{\isacharbrackright}{\kern0pt}{\isacharparenright}{\kern0pt}{\isacharparenright}{\kern0pt}\ \isavar{{\isasymDelta}}\ {\isacharparenleft}{\kern0pt}\isavar{ante}\ \isavar{K}\ {\isacharbrackleft}{\kern0pt}\isavar{u}{\isacharcomma}{\kern0pt}\ \isavar{z}{\isacharcomma}{\kern0pt}\ \isavar{j}{\isacharbrackright}{\kern0pt}{\isacharparenright}{\kern0pt}{\isasymrbrakk}\ {\isasymLongrightarrow}\ \isaconst{prf{\isacharunderscore}{\kern0pt}derives{\isachardot}{\kern0pt}entails}\ {\isacharparenleft}{\kern0pt}\isaconst{sri{\isacharunderscore}{\kern0pt}host{\isachardot}{\kern0pt}sri{\isacharunderscore}{\kern0pt}derives}\ \isavar{E}\ \isavar{ar}\ \isavar{ante}\ {\isacharparenleft}{\kern0pt}\isaconst{sri{\isacharunderscore}{\kern0pt}tab{\isachardot}{\kern0pt}sgf{\isacharunderscore}{\kern0pt}gfix}\ \isavar{E}\ \isavar{ar}{\isacharparenright}{\kern0pt}\ {\isacharparenleft}{\kern0pt}{\isasymlambda}{\isacharunderscore}{\kern0pt}\ {\isacharunderscore}{\kern0pt}{\isachardot}{\kern0pt}\ {\isacharbrackleft}{\kern0pt}{\isacharbrackright}{\kern0pt}{\isacharparenright}{\kern0pt}{\isacharparenright}{\kern0pt}\ \isavar{{\isasymDelta}}\ {\isacharparenleft}{\kern0pt}\isaconst{bsub}\ \isavar{j}\ \isavar{C}{\isacharparenright}{\kern0pt}}%
}%
\SNIP{SIGA-Paper-Statements:context:sgf-hostv+3-0}{%
\isakeywordONE{context}\isamarkupfalse%
\ sgf{\isacharunderscore}{\kern0pt}hostv%
}%
\SNIP{SIGA-Paper-Statements:thm:sgq-wf-of-acc-all+1-0}{%
\isakeywordONE{thm}\isamarkupfalse%
\ sgq{\isacharunderscore}{\kern0pt}wf{\isacharunderscore}{\kern0pt}of{\isacharunderscore}{\kern0pt}acc{\isacharunderscore}{\kern0pt}all%
\isanewline%
}%
\SNIP{SIGA-Paper-Statements:thm:sgq-wf-of-acc-all+1-1}{%
\isa{{\isasymlbrakk}\isaconst{sgf{\isacharunderscore}{\kern0pt}hostv}\ \isavar{slt}\ \isavar{sR}\ \isavar{E}\ \isavar{ar}\ \isavar{lv}\ \isavar{ante}{\isacharsemicolon}{\kern0pt}\ \isaconst{prf{\isacharunderscore}{\kern0pt}derives{\isachardot}{\kern0pt}entails}\ {\isacharparenleft}{\kern0pt}\isaconst{sri{\isacharunderscore}{\kern0pt}host{\isachardot}{\kern0pt}sri{\isacharunderscore}{\kern0pt}derives}\ \isavar{E}\ \isavar{ar}\ \isavar{ante}\ {\isacharparenleft}{\kern0pt}\isaconst{sri{\isacharunderscore}{\kern0pt}tab{\isachardot}{\kern0pt}sgf{\isacharunderscore}{\kern0pt}gfix}\ \isavar{E}\ \isavar{ar}{\isacharparenright}{\kern0pt}\ {\isacharparenleft}{\kern0pt}{\isasymlambda}{\isacharunderscore}{\kern0pt}\ {\isacharunderscore}{\kern0pt}{\isachardot}{\kern0pt}\ {\isacharbrackleft}{\kern0pt}{\isacharbrackright}{\kern0pt}{\isacharparenright}{\kern0pt}{\isacharparenright}{\kern0pt}\ {\isasymemptyset}\ {\isacharparenleft}{\kern0pt}\isactrlbold A\ \isactrlbold {\isasymcdot}\ {\isacharparenleft}{\kern0pt}\isactrlbold {\isasymlambda}\isaconst{sri{\isacharunderscore}{\kern0pt}acc}\ {\isacharparenleft}{\kern0pt}\isavar{sR}\ \isavar{r}{\isacharparenright}{\kern0pt}\ \isactrlbold {\isasymcdot}\ \isactrlbold v\isactrlsub {\isadigit{0}}{\isacharparenright}{\kern0pt}{\isacharparenright}{\kern0pt}{\isasymrbrakk}\ {\isasymLongrightarrow}\ \isaconst{wf{\isacharunderscore}{\kern0pt}on}\ \isactrlbold {\isasymnat}\ {\isacharbraceleft}{\kern0pt}{\isacharparenleft}{\kern0pt}\isabound{x}{\isacharcomma}{\kern0pt}\ \isabound{y}{\isacharparenright}{\kern0pt}{\isachardot}{\kern0pt}\ \isavar{slt}\ \isavar{r}\ \isabound{x}\ \isabound{y}{\isacharbraceright}{\kern0pt}}%
}%
\SNIP{SIGA-Paper-Statements:context:rga+55-0}{%
\isakeywordONE{context}\isamarkupfalse%
\ rga%
}%
\SNIP{SIGA-Paper-Statements:thm:sit-interp-0}{%
\isakeywordONE{thm}\isamarkupfalse%
\ sit{\isacharunderscore}{\kern0pt}interp%
\isanewline%
}%
\SNIP{SIGA-Paper-Statements:thm:sit-interp-1}{%
\isa{{\isasymlbrakk}\isaconst{sit{\isacharunderscore}{\kern0pt}spec{\isacharunderscore}{\kern0pt}ok}\ \isavar{S}{\isacharsemicolon}{\kern0pt}\ \isaconst{sit{\isacharunderscore}{\kern0pt}derives}\ \isavar{S}\ \isavar{D}\ \isavar{G}\ \isavar{C}{\isacharsemicolon}{\kern0pt}\ {\isasymforall}\isabound{A}{\isacharbar}{\kern0pt}{\isasymin}{\isacharbar}{\kern0pt}\isavar{G}{\isachardot}{\kern0pt}\ \isaconst{sit{\isacharunderscore}{\kern0pt}wf}\ \isavar{S}\ \isabound{A}\ {\isasymand}\ \isaconst{sit{\isacharunderscore}{\kern0pt}vars}\ \isavar{D}\ \isabound{A}{\isasymrbrakk}\ {\isasymLongrightarrow}\ \isaconst{prf{\isacharunderscore}{\kern0pt}derives{\isachardot}{\kern0pt}entails}\ {\isacharparenleft}{\kern0pt}\isaconst{sri{\isacharunderscore}{\kern0pt}host{\isachardot}{\kern0pt}sri{\isacharunderscore}{\kern0pt}derives}\ \isaconst{rku{\isacharunderscore}{\kern0pt}E}\ \isaconst{rku{\isacharunderscore}{\kern0pt}ar}\ \isaconst{rku{\isacharunderscore}{\kern0pt}ante}\ {\isacharparenleft}{\kern0pt}\isaconst{sri{\isacharunderscore}{\kern0pt}tab{\isachardot}{\kern0pt}sgf{\isacharunderscore}{\kern0pt}gfix}\ \isaconst{rku{\isacharunderscore}{\kern0pt}E}\ \isaconst{rku{\isacharunderscore}{\kern0pt}ar}{\isacharparenright}{\kern0pt}\ {\isacharparenleft}{\kern0pt}{\isasymlambda}{\isacharunderscore}{\kern0pt}\ {\isacharunderscore}{\kern0pt}{\isachardot}{\kern0pt}\ {\isacharbrackleft}{\kern0pt}{\isacharbrackright}{\kern0pt}{\isacharparenright}{\kern0pt}{\isacharparenright}{\kern0pt}\ {\isacharparenleft}{\kern0pt}\isaconst{natHyps}\ \isavar{D}\ {\isacharbar}{\kern0pt}{\isasymunion}{\isacharbar}{\kern0pt}\ \isaconst{sit{\isacharunderscore}{\kern0pt}tr}\ {\isacharparenleft}{\kern0pt}\isaconst{sit{\isacharunderscore}{\kern0pt}W}\ \isavar{S}{\isacharparenright}{\kern0pt}\ {\isacharbar}{\kern0pt}{\isacharbackquote}{\kern0pt}{\isacharbar}{\kern0pt}\ \isavar{G}{\isacharparenright}{\kern0pt}\ {\isacharparenleft}{\kern0pt}\isaconst{sit{\isacharunderscore}{\kern0pt}tr}\ {\isacharparenleft}{\kern0pt}\isaconst{sit{\isacharunderscore}{\kern0pt}W}\ \isavar{S}{\isacharparenright}{\kern0pt}\ \isavar{C}{\isacharparenright}{\kern0pt}}%
}%
\SNIP{SIGA-Paper-Statements:thm:sit-interp-dar-0}{%
\isakeywordONE{thm}\isamarkupfalse%
\ sit{\isacharunderscore}{\kern0pt}interp{\isacharunderscore}{\kern0pt}dar%
\isanewline%
}%
\SNIP{SIGA-Paper-Statements:thm:sit-interp-dar-1}{%
\isa{{\isasymlbrakk}\isaconst{sit{\isacharunderscore}{\kern0pt}spec{\isacharunderscore}{\kern0pt}ok}\ \isavar{S}{\isacharsemicolon}{\kern0pt}\ \isaconst{sit{\isacharunderscore}{\kern0pt}derives}\ \isavar{S}\ {\isacharbraceleft}{\kern0pt}{\isacharbar}{\kern0pt}{\isacharbar}{\kern0pt}{\isacharbraceright}{\kern0pt}\ {\isacharbraceleft}{\kern0pt}{\isacharbar}{\kern0pt}{\isacharbar}{\kern0pt}{\isacharbraceright}{\kern0pt}\ \isavar{C}{\isacharsemicolon}{\kern0pt}\ \isaconst{sit{\isacharunderscore}{\kern0pt}dar}\ \isavar{C}{\isasymrbrakk}\ {\isasymLongrightarrow}\ \isaconst{prf{\isacharunderscore}{\kern0pt}derives{\isachardot}{\kern0pt}entails}\ {\isacharparenleft}{\kern0pt}\isaconst{sri{\isacharunderscore}{\kern0pt}host{\isachardot}{\kern0pt}sri{\isacharunderscore}{\kern0pt}derives}\ \isaconst{rku{\isacharunderscore}{\kern0pt}E}\ \isaconst{rku{\isacharunderscore}{\kern0pt}ar}\ \isaconst{rku{\isacharunderscore}{\kern0pt}ante}\ {\isacharparenleft}{\kern0pt}\isaconst{sri{\isacharunderscore}{\kern0pt}tab{\isachardot}{\kern0pt}sgf{\isacharunderscore}{\kern0pt}gfix}\ \isaconst{rku{\isacharunderscore}{\kern0pt}E}\ \isaconst{rku{\isacharunderscore}{\kern0pt}ar}{\isacharparenright}{\kern0pt}\ {\isacharparenleft}{\kern0pt}{\isasymlambda}{\isacharunderscore}{\kern0pt}\ {\isacharunderscore}{\kern0pt}{\isachardot}{\kern0pt}\ {\isacharbrackleft}{\kern0pt}{\isacharbrackright}{\kern0pt}{\isacharparenright}{\kern0pt}{\isacharparenright}{\kern0pt}\ {\isasymemptyset}\ {\isacharparenleft}{\kern0pt}\isaconst{sit{\isacharunderscore}{\kern0pt}rgd}\ \isavar{C}{\isacharparenright}{\kern0pt}\isasep\isanewline
}%
\SNIP{SIGA-Paper-Statements:thm:sit-interp-dar-2}{%
{\isasymlbrakk}\isaconst{sit{\isacharunderscore}{\kern0pt}spec{\isacharunderscore}{\kern0pt}ok}\ \isavar{S}{\isacharsemicolon}{\kern0pt}\ \isaconst{sit{\isacharunderscore}{\kern0pt}derives}\ \isavar{S}\ {\isacharbraceleft}{\kern0pt}{\isacharbar}{\kern0pt}{\isacharbar}{\kern0pt}{\isacharbraceright}{\kern0pt}\ {\isacharbraceleft}{\kern0pt}{\isacharbar}{\kern0pt}{\isacharbar}{\kern0pt}{\isacharbraceright}{\kern0pt}\ \isavar{C}{\isacharsemicolon}{\kern0pt}\ \isaconst{sit{\isacharunderscore}{\kern0pt}dar}\ \isavar{C}{\isasymrbrakk}\ {\isasymLongrightarrow}\ \isaconst{wft}\ {\isacharparenleft}{\kern0pt}\isaconst{sit{\isacharunderscore}{\kern0pt}rgd}\ \isavar{C}{\isacharparenright}{\kern0pt}}%
}%
\SNIP{SIGA-Paper-Statements:thm:sit-consistent-0}{%
\isakeywordONE{thm}\isamarkupfalse%
\ sit{\isacharunderscore}{\kern0pt}consistent%
\isanewline%
}%
\SNIP{SIGA-Paper-Statements:thm:sit-consistent-1}{%
\isa{\isaconst{sit{\isacharunderscore}{\kern0pt}spec{\isacharunderscore}{\kern0pt}ok}\ \isavar{S}\ {\isasymLongrightarrow}\ {\isasymnot}\ \isaconst{sit{\isacharunderscore}{\kern0pt}derives}\ \isavar{S}\ {\isacharbraceleft}{\kern0pt}{\isacharbar}{\kern0pt}{\isacharbar}{\kern0pt}{\isacharbraceright}{\kern0pt}\ {\isacharbraceleft}{\kern0pt}{\isacharbar}{\kern0pt}{\isacharbar}{\kern0pt}{\isacharbraceright}{\kern0pt}\ \isaconst{sitBot}}%
}%
\SNIP{SIGA-Paper-Statements:thm:sit-ind-ax-0}{%
\isakeywordONE{thm}\isamarkupfalse%
\ sit{\isacharunderscore}{\kern0pt}ind{\isacharunderscore}{\kern0pt}ax%
\isanewline%
}%
\SNIP{SIGA-Paper-Statements:thm:sit-ind-ax-1}{%
\isa{{\isasymlbrakk}\isaconst{sit{\isacharunderscore}{\kern0pt}spec{\isacharunderscore}{\kern0pt}ok}\ \isavar{S}{\isacharsemicolon}{\kern0pt}\ \isavar{i}\ {\isacharless}{\kern0pt}\ \isaconst{length}\ \isavar{S}{\isacharsemicolon}{\kern0pt}\ \isaconst{wfcW}\ {\isacharparenleft}{\kern0pt}\isaconst{wftx}\ \isaconst{rku{\isacharunderscore}{\kern0pt}E}{\isacharparenright}{\kern0pt}\ \isavar{{\isasymGamma}}{\isacharsemicolon}{\kern0pt}\ {\isasymforall}\isabound{v}{\isasymin}\isaconst{set}\ {\isacharparenleft}{\kern0pt}\isaconst{sit{\isacharunderscore}{\kern0pt}fvs}\ {\isacharparenleft}{\kern0pt}\isaconst{sit{\isacharunderscore}{\kern0pt}IndAx}\ \isavar{i}\ {\isacharparenleft}{\kern0pt}\isaconst{fst}\ {\isacharparenleft}{\kern0pt}\isavar{S}\ {\isacharbang}{\kern0pt}\ \isavar{i}{\isacharparenright}{\kern0pt}{\isacharparenright}{\kern0pt}\ {\isacharparenleft}{\kern0pt}\isaconst{snd}\ {\isacharparenleft}{\kern0pt}\isavar{S}\ {\isacharbang}{\kern0pt}\ \isavar{i}{\isacharparenright}{\kern0pt}{\isacharparenright}{\kern0pt}\ \isavar{F}{\isacharparenright}{\kern0pt}{\isacharparenright}{\kern0pt}{\isachardot}{\kern0pt}\ \isaconst{prf{\isacharunderscore}{\kern0pt}derives{\isachardot}{\kern0pt}entails}\ {\isacharparenleft}{\kern0pt}\isaconst{sri{\isacharunderscore}{\kern0pt}host{\isachardot}{\kern0pt}sri{\isacharunderscore}{\kern0pt}derives}\ \isaconst{rku{\isacharunderscore}{\kern0pt}E}\ \isaconst{rku{\isacharunderscore}{\kern0pt}ar}\ \isaconst{rku{\isacharunderscore}{\kern0pt}ante}\ {\isacharparenleft}{\kern0pt}\isaconst{sri{\isacharunderscore}{\kern0pt}tab{\isachardot}{\kern0pt}sgf{\isacharunderscore}{\kern0pt}gfix}\ \isaconst{rku{\isacharunderscore}{\kern0pt}E}\ \isaconst{rku{\isacharunderscore}{\kern0pt}ar}{\isacharparenright}{\kern0pt}\ {\isacharparenleft}{\kern0pt}{\isasymlambda}{\isacharunderscore}{\kern0pt}\ {\isacharunderscore}{\kern0pt}{\isachardot}{\kern0pt}\ {\isacharbrackleft}{\kern0pt}{\isacharbrackright}{\kern0pt}{\isacharparenright}{\kern0pt}{\isacharparenright}{\kern0pt}\ \isavar{{\isasymGamma}}\ {\isacharparenleft}{\kern0pt}\isaconst{trmVar}\ \isabound{v}\ \isactrlbold N{\isacharparenright}{\kern0pt}{\isasymrbrakk}\ {\isasymLongrightarrow}\ \isaconst{prf{\isacharunderscore}{\kern0pt}derives{\isachardot}{\kern0pt}entails}\ {\isacharparenleft}{\kern0pt}\isaconst{sri{\isacharunderscore}{\kern0pt}host{\isachardot}{\kern0pt}sri{\isacharunderscore}{\kern0pt}derives}\ \isaconst{rku{\isacharunderscore}{\kern0pt}E}\ \isaconst{rku{\isacharunderscore}{\kern0pt}ar}\ \isaconst{rku{\isacharunderscore}{\kern0pt}ante}\ {\isacharparenleft}{\kern0pt}\isaconst{sri{\isacharunderscore}{\kern0pt}tab{\isachardot}{\kern0pt}sgf{\isacharunderscore}{\kern0pt}gfix}\ \isaconst{rku{\isacharunderscore}{\kern0pt}E}\ \isaconst{rku{\isacharunderscore}{\kern0pt}ar}{\isacharparenright}{\kern0pt}\ {\isacharparenleft}{\kern0pt}{\isasymlambda}{\isacharunderscore}{\kern0pt}\ {\isacharunderscore}{\kern0pt}{\isachardot}{\kern0pt}\ {\isacharbrackleft}{\kern0pt}{\isacharbrackright}{\kern0pt}{\isacharparenright}{\kern0pt}{\isacharparenright}{\kern0pt}\ \isavar{{\isasymGamma}}\ {\isacharparenleft}{\kern0pt}\isaconst{sit{\isacharunderscore}{\kern0pt}tr}\ {\isacharparenleft}{\kern0pt}\isaconst{sit{\isacharunderscore}{\kern0pt}W}\ \isavar{S}{\isacharparenright}{\kern0pt}\ {\isacharparenleft}{\kern0pt}\isaconst{sit{\isacharunderscore}{\kern0pt}IndAx}\ \isavar{i}\ {\isacharparenleft}{\kern0pt}\isaconst{fst}\ {\isacharparenleft}{\kern0pt}\isavar{S}\ {\isacharbang}{\kern0pt}\ \isavar{i}{\isacharparenright}{\kern0pt}{\isacharparenright}{\kern0pt}\ {\isacharparenleft}{\kern0pt}\isaconst{snd}\ {\isacharparenleft}{\kern0pt}\isavar{S}\ {\isacharbang}{\kern0pt}\ \isavar{i}{\isacharparenright}{\kern0pt}{\isacharparenright}{\kern0pt}\ \isavar{F}{\isacharparenright}{\kern0pt}{\isacharparenright}{\kern0pt}}%
}%
\SNIP{SIGA-Paper-Statements:thm:sit-rgd-iff-0}{%
\isakeywordONE{thm}\isamarkupfalse%
\ sit{\isacharunderscore}{\kern0pt}rgd{\isacharunderscore}{\kern0pt}iff%
\isanewline%
}%
\SNIP{SIGA-Paper-Statements:thm:sit-rgd-iff-1}{%
\isa{{\isasymlbrakk}\isaconst{sit{\isacharunderscore}{\kern0pt}Wok}\ \isavar{Ws}{\isacharsemicolon}{\kern0pt}\ \isaconst{sit{\isacharunderscore}{\kern0pt}dq}\ \isavar{A}{\isacharsemicolon}{\kern0pt}\ \isaconst{sit{\isacharunderscore}{\kern0pt}vars}\ \isavar{D}\ \isavar{A}{\isacharsemicolon}{\kern0pt}\ \isaconst{natHyps}\ \isavar{D}\ {\isacharbar}{\kern0pt}{\isasymsubseteq}{\isacharbar}{\kern0pt}\ \isavar{{\isasymGamma}}{\isacharsemicolon}{\kern0pt}\ \isaconst{wfcW}\ {\isacharparenleft}{\kern0pt}\isaconst{wftx}\ \isaconst{rku{\isacharunderscore}{\kern0pt}E}{\isacharparenright}{\kern0pt}\ \isavar{{\isasymGamma}}{\isasymrbrakk}\ {\isasymLongrightarrow}\ {\isacharparenleft}{\kern0pt}\isaconst{prf{\isacharunderscore}{\kern0pt}derives{\isachardot}{\kern0pt}entails}\ {\isacharparenleft}{\kern0pt}\isaconst{sri{\isacharunderscore}{\kern0pt}host{\isachardot}{\kern0pt}sri{\isacharunderscore}{\kern0pt}derives}\ \isaconst{rku{\isacharunderscore}{\kern0pt}E}\ \isaconst{rku{\isacharunderscore}{\kern0pt}ar}\ \isaconst{rku{\isacharunderscore}{\kern0pt}ante}\ {\isacharparenleft}{\kern0pt}\isaconst{sri{\isacharunderscore}{\kern0pt}tab{\isachardot}{\kern0pt}sgf{\isacharunderscore}{\kern0pt}gfix}\ \isaconst{rku{\isacharunderscore}{\kern0pt}E}\ \isaconst{rku{\isacharunderscore}{\kern0pt}ar}{\isacharparenright}{\kern0pt}\ {\isacharparenleft}{\kern0pt}{\isasymlambda}{\isacharunderscore}{\kern0pt}\ {\isacharunderscore}{\kern0pt}{\isachardot}{\kern0pt}\ {\isacharbrackleft}{\kern0pt}{\isacharbrackright}{\kern0pt}{\isacharparenright}{\kern0pt}{\isacharparenright}{\kern0pt}\ \isavar{{\isasymGamma}}\ {\isacharparenleft}{\kern0pt}\isaconst{sit{\isacharunderscore}{\kern0pt}tr}\ \isavar{Ws}\ \isavar{A}{\isacharparenright}{\kern0pt}\ {\isasymlongrightarrow}\ \isaconst{prf{\isacharunderscore}{\kern0pt}derives{\isachardot}{\kern0pt}entails}\ {\isacharparenleft}{\kern0pt}\isaconst{sri{\isacharunderscore}{\kern0pt}host{\isachardot}{\kern0pt}sri{\isacharunderscore}{\kern0pt}derives}\ \isaconst{rku{\isacharunderscore}{\kern0pt}E}\ \isaconst{rku{\isacharunderscore}{\kern0pt}ar}\ \isaconst{rku{\isacharunderscore}{\kern0pt}ante}\ {\isacharparenleft}{\kern0pt}\isaconst{sri{\isacharunderscore}{\kern0pt}tab{\isachardot}{\kern0pt}sgf{\isacharunderscore}{\kern0pt}gfix}\ \isaconst{rku{\isacharunderscore}{\kern0pt}E}\ \isaconst{rku{\isacharunderscore}{\kern0pt}ar}{\isacharparenright}{\kern0pt}\ {\isacharparenleft}{\kern0pt}{\isasymlambda}{\isacharunderscore}{\kern0pt}\ {\isacharunderscore}{\kern0pt}{\isachardot}{\kern0pt}\ {\isacharbrackleft}{\kern0pt}{\isacharbrackright}{\kern0pt}{\isacharparenright}{\kern0pt}{\isacharparenright}{\kern0pt}\ \isavar{{\isasymGamma}}\ {\isacharparenleft}{\kern0pt}\isaconst{sit{\isacharunderscore}{\kern0pt}rgd}\ \isavar{A}{\isacharparenright}{\kern0pt}{\isacharparenright}{\kern0pt}\ {\isasymand}\ {\isacharparenleft}{\kern0pt}\isaconst{prf{\isacharunderscore}{\kern0pt}derives{\isachardot}{\kern0pt}entails}\ {\isacharparenleft}{\kern0pt}\isaconst{sri{\isacharunderscore}{\kern0pt}host{\isachardot}{\kern0pt}sri{\isacharunderscore}{\kern0pt}derives}\ \isaconst{rku{\isacharunderscore}{\kern0pt}E}\ \isaconst{rku{\isacharunderscore}{\kern0pt}ar}\ \isaconst{rku{\isacharunderscore}{\kern0pt}ante}\ {\isacharparenleft}{\kern0pt}\isaconst{sri{\isacharunderscore}{\kern0pt}tab{\isachardot}{\kern0pt}sgf{\isacharunderscore}{\kern0pt}gfix}\ \isaconst{rku{\isacharunderscore}{\kern0pt}E}\ \isaconst{rku{\isacharunderscore}{\kern0pt}ar}{\isacharparenright}{\kern0pt}\ {\isacharparenleft}{\kern0pt}{\isasymlambda}{\isacharunderscore}{\kern0pt}\ {\isacharunderscore}{\kern0pt}{\isachardot}{\kern0pt}\ {\isacharbrackleft}{\kern0pt}{\isacharbrackright}{\kern0pt}{\isacharparenright}{\kern0pt}{\isacharparenright}{\kern0pt}\ \isavar{{\isasymGamma}}\ {\isacharparenleft}{\kern0pt}\isaconst{sit{\isacharunderscore}{\kern0pt}rgd}\ \isavar{A}{\isacharparenright}{\kern0pt}\ {\isasymlongrightarrow}\ \isaconst{prf{\isacharunderscore}{\kern0pt}derives{\isachardot}{\kern0pt}entails}\ {\isacharparenleft}{\kern0pt}\isaconst{sri{\isacharunderscore}{\kern0pt}host{\isachardot}{\kern0pt}sri{\isacharunderscore}{\kern0pt}derives}\ \isaconst{rku{\isacharunderscore}{\kern0pt}E}\ \isaconst{rku{\isacharunderscore}{\kern0pt}ar}\ \isaconst{rku{\isacharunderscore}{\kern0pt}ante}\ {\isacharparenleft}{\kern0pt}\isaconst{sri{\isacharunderscore}{\kern0pt}tab{\isachardot}{\kern0pt}sgf{\isacharunderscore}{\kern0pt}gfix}\ \isaconst{rku{\isacharunderscore}{\kern0pt}E}\ \isaconst{rku{\isacharunderscore}{\kern0pt}ar}{\isacharparenright}{\kern0pt}\ {\isacharparenleft}{\kern0pt}{\isasymlambda}{\isacharunderscore}{\kern0pt}\ {\isacharunderscore}{\kern0pt}{\isachardot}{\kern0pt}\ {\isacharbrackleft}{\kern0pt}{\isacharbrackright}{\kern0pt}{\isacharparenright}{\kern0pt}{\isacharparenright}{\kern0pt}\ \isavar{{\isasymGamma}}\ {\isacharparenleft}{\kern0pt}\isaconst{sit{\isacharunderscore}{\kern0pt}tr}\ \isavar{Ws}\ \isavar{A}{\isacharparenright}{\kern0pt}{\isacharparenright}{\kern0pt}}%
}%
\SNIP{SIGA-Paper-Statements:thm:sit-derives-sub-0}{%
\isakeywordONE{thm}\isamarkupfalse%
\ sit{\isacharunderscore}{\kern0pt}derives{\isacharunderscore}{\kern0pt}sub%
\isanewline%
}%
\SNIP{SIGA-Paper-Statements:thm:sit-derives-sub-1}{%
\isa{{\isasymlbrakk}\isaconst{sit{\isacharunderscore}{\kern0pt}spec{\isacharunderscore}{\kern0pt}ok}\ \isavar{S}{\isacharsemicolon}{\kern0pt}\ \isaconst{sit{\isacharunderscore}{\kern0pt}derives}\ \isavar{S}\ \isavar{D}\ \isavar{G}\ \isavar{C}{\isacharsemicolon}{\kern0pt}\ \isaconst{sit{\isacharunderscore}{\kern0pt}smap}\ \isavar{D}\ \isavar{D{\isacharprime}{\kern0pt}}\ \isavar{{\isasymsigma}}{\isacharsemicolon}{\kern0pt}\ \isaconst{sit{\isacharunderscore}{\kern0pt}sub}\ \isavar{{\isasymsigma}}\ {\isacharbar}{\kern0pt}{\isacharbackquote}{\kern0pt}{\isacharbar}{\kern0pt}\ \isavar{G}\ {\isacharbar}{\kern0pt}{\isasymsubseteq}{\isacharbar}{\kern0pt}\ \isavar{G{\isacharprime}{\kern0pt}}{\isasymrbrakk}\ {\isasymLongrightarrow}\ \isaconst{sit{\isacharunderscore}{\kern0pt}derives}\ \isavar{S}\ \isavar{D{\isacharprime}{\kern0pt}}\ \isavar{G{\isacharprime}{\kern0pt}}\ {\isacharparenleft}{\kern0pt}\isaconst{sit{\isacharunderscore}{\kern0pt}sub}\ \isavar{{\isasymsigma}}\ \isavar{C}{\isacharparenright}{\kern0pt}}%
}%
\SNIP{SIGA-Paper-Statements:thm:sit-ind-axiom-0}{%
\isakeywordONE{thm}\isamarkupfalse%
\ sit{\isacharunderscore}{\kern0pt}ind{\isacharunderscore}{\kern0pt}axiom%
\isanewline%
}%
\SNIP{SIGA-Paper-Statements:thm:sit-ind-axiom-1}{%
\isa{{\isasymlbrakk}\isaconst{sit{\isacharunderscore}{\kern0pt}spec{\isacharunderscore}{\kern0pt}ok}\ \isavar{S}{\isacharsemicolon}{\kern0pt}\ \isaconst{sit{\isacharunderscore}{\kern0pt}wf}\ \isavar{S}\ \isavar{A}{\isacharsemicolon}{\kern0pt}\ \isaconst{sit{\isacharunderscore}{\kern0pt}vars}\ \isavar{D}\ {\isacharparenleft}{\kern0pt}\isaconst{sitAll}\ \isavar{A}{\isacharparenright}{\kern0pt}{\isasymrbrakk}\ {\isasymLongrightarrow}\ \isaconst{sit{\isacharunderscore}{\kern0pt}derives}\ \isavar{S}\ \isavar{D}\ \isavar{G}\ {\isacharparenleft}{\kern0pt}\isaconst{sit{\isacharunderscore}{\kern0pt}IndF}\ \isavar{A}{\isacharparenright}{\kern0pt}}%
}%
\SNIP{SIGA-Paper-Statements:thm:sit-fp-inv-0}{%
\isakeywordONE{thm}\isamarkupfalse%
\ sit{\isacharunderscore}{\kern0pt}fp{\isacharunderscore}{\kern0pt}inv%
\isanewline%
}%
\SNIP{SIGA-Paper-Statements:thm:sit-fp-inv-1}{%
\isa{{\isasymlbrakk}\isaconst{sit{\isacharunderscore}{\kern0pt}spec{\isacharunderscore}{\kern0pt}ok}\ \isavar{S}{\isacharsemicolon}{\kern0pt}\ \isavar{i}\ {\isacharless}{\kern0pt}\ \isaconst{length}\ \isavar{S}{\isasymrbrakk}\ {\isasymLongrightarrow}\ \isaconst{sit{\isacharunderscore}{\kern0pt}derives}\ \isavar{S}\ \isavar{D}\ \isavar{G}\ {\isacharparenleft}{\kern0pt}\isaconst{sitAll}\ {\isacharparenleft}{\kern0pt}\isaconst{sitImp}\ {\isacharparenleft}{\kern0pt}\isaconst{sitP}\ \isavar{i}\ {\isacharparenleft}{\kern0pt}\isaconst{sitV}\ {\isadigit{0}}{\isacharparenright}{\kern0pt}{\isacharparenright}{\kern0pt}\ {\isacharparenleft}{\kern0pt}\isaconst{sit{\isacharunderscore}{\kern0pt}cloF}\ {\isacharparenleft}{\kern0pt}\isaconst{fst}\ {\isacharparenleft}{\kern0pt}\isavar{S}\ {\isacharbang}{\kern0pt}\ \isavar{i}{\isacharparenright}{\kern0pt}{\isacharparenright}{\kern0pt}\ {\isacharparenleft}{\kern0pt}\isaconst{snd}\ {\isacharparenleft}{\kern0pt}\isavar{S}\ {\isacharbang}{\kern0pt}\ \isavar{i}{\isacharparenright}{\kern0pt}{\isacharparenright}{\kern0pt}\ {\isacharparenleft}{\kern0pt}\isaconst{sitP}\ \isavar{i}\ {\isacharparenleft}{\kern0pt}\isaconst{sitV}\ {\isadigit{0}}{\isacharparenright}{\kern0pt}{\isacharparenright}{\kern0pt}{\isacharparenright}{\kern0pt}{\isacharparenright}{\kern0pt}{\isacharparenright}{\kern0pt}}%
}%
\SNIP{SIGA-Paper-Statements:thm:sit-prS-all-0}{%
\isakeywordONE{thm}\isamarkupfalse%
\ sit{\isacharunderscore}{\kern0pt}prS{\isacharunderscore}{\kern0pt}all%
\isanewline%
}%
\SNIP{SIGA-Paper-Statements:thm:sit-prS-all-1}{%
\isa{\isaconst{sit{\isacharunderscore}{\kern0pt}derives}\ \isaconst{sit{\isacharunderscore}{\kern0pt}prS}\ \isavar{D}\ \isavar{G}\ {\isacharparenleft}{\kern0pt}\isaconst{sitAll}\ {\isacharparenleft}{\kern0pt}\isaconst{sitP}\ {\isadigit{0}}\ {\isacharparenleft}{\kern0pt}\isaconst{sitV}\ {\isadigit{0}}{\isacharparenright}{\kern0pt}{\isacharparenright}{\kern0pt}{\isacharparenright}{\kern0pt}}%
}%
\SNIP{SIGA-Paper-Statements:context:rga+56-0}{%
\isakeywordONE{context}\isamarkupfalse%
\ rga%
}%
\SNIP{SIGA-Paper-Statements:thm:sit-prS-host-0}{%
\isakeywordONE{thm}\isamarkupfalse%
\ sit{\isacharunderscore}{\kern0pt}prS{\isacharunderscore}{\kern0pt}host%
\isanewline%
}%
\SNIP{SIGA-Paper-Statements:thm:sit-prS-host-1}{%
\isa{\isaconst{prf{\isacharunderscore}{\kern0pt}derives{\isachardot}{\kern0pt}entails}\ {\isacharparenleft}{\kern0pt}\isaconst{sri{\isacharunderscore}{\kern0pt}host{\isachardot}{\kern0pt}sri{\isacharunderscore}{\kern0pt}derives}\ \isaconst{rku{\isacharunderscore}{\kern0pt}E}\ \isaconst{rku{\isacharunderscore}{\kern0pt}ar}\ \isaconst{rku{\isacharunderscore}{\kern0pt}ante}\ {\isacharparenleft}{\kern0pt}\isaconst{sri{\isacharunderscore}{\kern0pt}tab{\isachardot}{\kern0pt}sgf{\isacharunderscore}{\kern0pt}gfix}\ \isaconst{rku{\isacharunderscore}{\kern0pt}E}\ \isaconst{rku{\isacharunderscore}{\kern0pt}ar}{\isacharparenright}{\kern0pt}\ {\isacharparenleft}{\kern0pt}{\isasymlambda}{\isacharunderscore}{\kern0pt}\ {\isacharunderscore}{\kern0pt}{\isachardot}{\kern0pt}\ {\isacharbrackleft}{\kern0pt}{\isacharbrackright}{\kern0pt}{\isacharparenright}{\kern0pt}{\isacharparenright}{\kern0pt}\ {\isasymemptyset}\ {\isacharparenleft}{\kern0pt}\isaconst{allq}\ {\isacharparenleft}{\kern0pt}\isaconst{sit{\isacharunderscore}{\kern0pt}W}\ \isaconst{sit{\isacharunderscore}{\kern0pt}prS}\ {\isadigit{0}}\ \isactrlbold {\isasymcdot}\ \isactrlbold v\isactrlsub {\isadigit{0}}{\isacharparenright}{\kern0pt}{\isacharparenright}{\kern0pt}}%
}%
\SNIP{SIGA-Paper-Statements:thm:sit-S2-ok-0}{%
\isakeywordONE{thm}\isamarkupfalse%
\ sit{\isacharunderscore}{\kern0pt}S{\isadigit{2}}{\isacharunderscore}{\kern0pt}ok%
\isanewline%
}%
\SNIP{SIGA-Paper-Statements:thm:sit-S2-ok-1}{%
\isa{\isaconst{sit{\isacharunderscore}{\kern0pt}spec{\isacharunderscore}{\kern0pt}ok}\ {\isacharparenleft}{\kern0pt}\isaconst{sit{\isacharunderscore}{\kern0pt}S{\isadigit{2}}}\ \isavar{g}\ \isavar{f}{\isacharparenright}{\kern0pt}}%
}%
\SNIP{SIGA-Paper-Statements:context:rga+57-0}{%
\isakeywordONE{context}\isamarkupfalse%
\ rga%
}%
\SNIP{SIGA-Paper-Statements:thm:sit-S2-ind-host-0}{%
\isakeywordONE{thm}\isamarkupfalse%
\ sit{\isacharunderscore}{\kern0pt}S{\isadigit{2}}{\isacharunderscore}{\kern0pt}ind{\isacharunderscore}{\kern0pt}host%
\isanewline%
}%
\SNIP{SIGA-Paper-Statements:thm:sit-S2-ind-host-1}{%
\isa{{\isasymlbrakk}\isaconst{set}\ {\isacharparenleft}{\kern0pt}\isaconst{sit{\isacharunderscore}{\kern0pt}fvs}\ \isavar{F}{\isacharparenright}{\kern0pt}\ {\isasymsubseteq}\ {\isacharbraceleft}{\kern0pt}{\isadigit{0}}{\isacharbraceright}{\kern0pt}{\isacharsemicolon}{\kern0pt}\ \isaconst{sit{\isacharunderscore}{\kern0pt}wf}\ {\isacharparenleft}{\kern0pt}\isaconst{sit{\isacharunderscore}{\kern0pt}S{\isadigit{2}}}\ \isavar{g}\ \isavar{f}{\isacharparenright}{\kern0pt}\ \isavar{F}{\isasymrbrakk}\ {\isasymLongrightarrow}\ \isaconst{prf{\isacharunderscore}{\kern0pt}derives{\isachardot}{\kern0pt}entails}\ {\isacharparenleft}{\kern0pt}\isaconst{sri{\isacharunderscore}{\kern0pt}host{\isachardot}{\kern0pt}sri{\isacharunderscore}{\kern0pt}derives}\ \isaconst{rku{\isacharunderscore}{\kern0pt}E}\ \isaconst{rku{\isacharunderscore}{\kern0pt}ar}\ \isaconst{rku{\isacharunderscore}{\kern0pt}ante}\ {\isacharparenleft}{\kern0pt}\isaconst{sri{\isacharunderscore}{\kern0pt}tab{\isachardot}{\kern0pt}sgf{\isacharunderscore}{\kern0pt}gfix}\ \isaconst{rku{\isacharunderscore}{\kern0pt}E}\ \isaconst{rku{\isacharunderscore}{\kern0pt}ar}{\isacharparenright}{\kern0pt}\ {\isacharparenleft}{\kern0pt}{\isasymlambda}{\isacharunderscore}{\kern0pt}\ {\isacharunderscore}{\kern0pt}{\isachardot}{\kern0pt}\ {\isacharbrackleft}{\kern0pt}{\isacharbrackright}{\kern0pt}{\isacharparenright}{\kern0pt}{\isacharparenright}{\kern0pt}\ {\isasymemptyset}\ {\isacharparenleft}{\kern0pt}\isaconst{sit{\isacharunderscore}{\kern0pt}tr}\ {\isacharparenleft}{\kern0pt}\isaconst{sit{\isacharunderscore}{\kern0pt}W}\ {\isacharparenleft}{\kern0pt}\isaconst{sit{\isacharunderscore}{\kern0pt}S{\isadigit{2}}}\ \isavar{g}\ \isavar{f}{\isacharparenright}{\kern0pt}{\isacharparenright}{\kern0pt}\ {\isacharparenleft}{\kern0pt}\isaconst{sit{\isacharunderscore}{\kern0pt}IndAx}\ {\isadigit{1}}\ {\isacharparenleft}{\kern0pt}\isaconst{sit{\isacharunderscore}{\kern0pt}M}\ \isavar{g}{\isacharparenright}{\kern0pt}\ {\isacharparenleft}{\kern0pt}\isaconst{sit{\isacharunderscore}{\kern0pt}R{\isadigit{1}}}\ \isavar{g}\ \isavar{f}{\isacharparenright}{\kern0pt}\ \isavar{F}{\isacharparenright}{\kern0pt}{\isacharparenright}{\kern0pt}}%
}%
\SNIP{SIGA-Paper-Statements:thm:sit-weakG-0}{%
\isakeywordONE{thm}\isamarkupfalse%
\ sit{\isacharunderscore}{\kern0pt}weakG%
\isanewline%
}%
\SNIP{SIGA-Paper-Statements:thm:sit-weakG-1}{%
\isa{{\isasymlbrakk}\isaconst{sit{\isacharunderscore}{\kern0pt}spec{\isacharunderscore}{\kern0pt}ok}\ \isavar{S}{\isacharsemicolon}{\kern0pt}\ \isaconst{sit{\isacharunderscore}{\kern0pt}derives}\ \isavar{S}\ \isavar{D}\ \isavar{G}\ \isavar{C}{\isacharsemicolon}{\kern0pt}\ \isavar{G}\ {\isacharbar}{\kern0pt}{\isasymsubseteq}{\isacharbar}{\kern0pt}\ \isavar{G{\isacharprime}{\kern0pt}}{\isasymrbrakk}\ {\isasymLongrightarrow}\ \isaconst{sit{\isacharunderscore}{\kern0pt}derives}\ \isavar{S}\ \isavar{D}\ \isavar{G{\isacharprime}{\kern0pt}}\ \isavar{C}}%
}%
\SNIP{SIGA-Paper-Statements:thm:sit-weakD-0}{%
\isakeywordONE{thm}\isamarkupfalse%
\ sit{\isacharunderscore}{\kern0pt}weakD%
\isanewline%
}%
\SNIP{SIGA-Paper-Statements:thm:sit-weakD-1}{%
\isa{{\isasymlbrakk}\isaconst{sit{\isacharunderscore}{\kern0pt}spec{\isacharunderscore}{\kern0pt}ok}\ \isavar{S}{\isacharsemicolon}{\kern0pt}\ \isaconst{sit{\isacharunderscore}{\kern0pt}derives}\ \isavar{S}\ \isavar{D}\ \isavar{G}\ \isavar{C}{\isacharsemicolon}{\kern0pt}\ \isavar{D}\ {\isacharbar}{\kern0pt}{\isasymsubseteq}{\isacharbar}{\kern0pt}\ \isavar{D{\isacharprime}{\kern0pt}}{\isasymrbrakk}\ {\isasymLongrightarrow}\ \isaconst{sit{\isacharunderscore}{\kern0pt}derives}\ \isavar{S}\ \isavar{D{\isacharprime}{\kern0pt}}\ \isavar{G}\ \isavar{C}}%
}%
\SNIP{SIGA-Paper-Statements:thm:sit-rename-0}{%
\isakeywordONE{thm}\isamarkupfalse%
\ sit{\isacharunderscore}{\kern0pt}rename%
\isanewline%
}%
\SNIP{SIGA-Paper-Statements:thm:sit-rename-1}{%
\isa{{\isasymlbrakk}\isaconst{sit{\isacharunderscore}{\kern0pt}spec{\isacharunderscore}{\kern0pt}ok}\ \isavar{S}{\isacharsemicolon}{\kern0pt}\ \isaconst{sit{\isacharunderscore}{\kern0pt}derives}\ \isavar{S}\ \isavar{D}\ \isavar{G}\ \isavar{C}{\isacharsemicolon}{\kern0pt}\ {\isasymAnd}\isabound{v}{\isachardot}{\kern0pt}\ \isabound{v}\ {\isacharbar}{\kern0pt}{\isasymin}{\isacharbar}{\kern0pt}\ \isavar{D}\ {\isasymLongrightarrow}\ \isavar{f}\ \isabound{v}\ {\isacharbar}{\kern0pt}{\isasymin}{\isacharbar}{\kern0pt}\ \isavar{D{\isacharprime}{\kern0pt}}{\isasymrbrakk}\ {\isasymLongrightarrow}\ \isaconst{sit{\isacharunderscore}{\kern0pt}derives}\ \isavar{S}\ \isavar{D{\isacharprime}{\kern0pt}}\ {\isacharparenleft}{\kern0pt}\isaconst{sit{\isacharunderscore}{\kern0pt}ren}\ \isavar{f}\ {\isacharbar}{\kern0pt}{\isacharbackquote}{\kern0pt}{\isacharbar}{\kern0pt}\ \isavar{G}{\isacharparenright}{\kern0pt}\ {\isacharparenleft}{\kern0pt}\isaconst{sit{\isacharunderscore}{\kern0pt}ren}\ \isavar{f}\ \isavar{C}{\isacharparenright}{\kern0pt}}%
}%
\SNIP{SIGA-Paper-Statements:thm:sit-subst1-0}{%
\isakeywordONE{thm}\isamarkupfalse%
\ sit{\isacharunderscore}{\kern0pt}subst{\isadigit{1}}%
\isanewline%
}%
\SNIP{SIGA-Paper-Statements:thm:sit-subst1-1}{%
\isa{{\isasymlbrakk}\isaconst{sit{\isacharunderscore}{\kern0pt}spec{\isacharunderscore}{\kern0pt}ok}\ \isavar{S}{\isacharsemicolon}{\kern0pt}\ \isaconst{sit{\isacharunderscore}{\kern0pt}derives}\ \isavar{S}\ {\isacharparenleft}{\kern0pt}\isavar{x}\ {\isasymtriangleright}\ \isavar{D}{\isacharparenright}{\kern0pt}\ \isavar{G}\ \isavar{C}{\isacharsemicolon}{\kern0pt}\ \isaconst{sit{\isacharunderscore}{\kern0pt}tvars}\ \isavar{D}\ \isavar{t}{\isasymrbrakk}\ {\isasymLongrightarrow}\ \isaconst{sit{\isacharunderscore}{\kern0pt}derives}\ \isavar{S}\ \isavar{D}\ {\isacharparenleft}{\kern0pt}\isaconst{sit{\isacharunderscore}{\kern0pt}sub}\ {\isacharparenleft}{\kern0pt}\isaconst{sit{\isacharunderscore}{\kern0pt}sg}\ \isavar{x}\ \isavar{t}{\isacharparenright}{\kern0pt}\ {\isacharbar}{\kern0pt}{\isacharbackquote}{\kern0pt}{\isacharbar}{\kern0pt}\ \isavar{G}{\isacharparenright}{\kern0pt}\ {\isacharparenleft}{\kern0pt}\isaconst{sit{\isacharunderscore}{\kern0pt}sub}\ {\isacharparenleft}{\kern0pt}\isaconst{sit{\isacharunderscore}{\kern0pt}sg}\ \isavar{x}\ \isavar{t}{\isacharparenright}{\kern0pt}\ \isavar{C}{\isacharparenright}{\kern0pt}}%
}%
\SNIP{SIGA-Paper-Statements:thm:sit-cut-0}{%
\isakeywordONE{thm}\isamarkupfalse%
\ sit{\isacharunderscore}{\kern0pt}cut%
\isanewline%
}%
\SNIP{SIGA-Paper-Statements:thm:sit-cut-1}{%
\isa{{\isasymlbrakk}\isaconst{sit{\isacharunderscore}{\kern0pt}derives}\ \isavar{S}\ \isavar{D}\ \isavar{G}\ \isavar{A}{\isacharsemicolon}{\kern0pt}\ \isaconst{sit{\isacharunderscore}{\kern0pt}ok}\ \isavar{S}\ \isavar{D}\ \isavar{A}{\isacharsemicolon}{\kern0pt}\ \isaconst{sit{\isacharunderscore}{\kern0pt}derives}\ \isavar{S}\ \isavar{D}\ {\isacharparenleft}{\kern0pt}\isavar{A}\ {\isasymtriangleright}\ \isavar{G}{\isacharparenright}{\kern0pt}\ \isavar{C}{\isasymrbrakk}\ {\isasymLongrightarrow}\ \isaconst{sit{\isacharunderscore}{\kern0pt}derives}\ \isavar{S}\ \isavar{D}\ \isavar{G}\ \isavar{C}}%
}%
\SNIP{SIGA-Paper-Statements:thm:sit-eq-sym-0}{%
\isakeywordONE{thm}\isamarkupfalse%
\ sit{\isacharunderscore}{\kern0pt}eq{\isacharunderscore}{\kern0pt}sym%
\isanewline%
}%
\SNIP{SIGA-Paper-Statements:thm:sit-eq-sym-1}{%
\isa{{\isasymlbrakk}\isaconst{sit{\isacharunderscore}{\kern0pt}derives}\ \isavar{S}\ \isavar{D}\ \isavar{G}\ {\isacharparenleft}{\kern0pt}\isaconst{sitEq}\ \isavar{s}\ \isavar{t}{\isacharparenright}{\kern0pt}{\isacharsemicolon}{\kern0pt}\ \isaconst{sit{\isacharunderscore}{\kern0pt}tvars}\ \isavar{D}\ \isavar{s}{\isasymrbrakk}\ {\isasymLongrightarrow}\ \isaconst{sit{\isacharunderscore}{\kern0pt}derives}\ \isavar{S}\ \isavar{D}\ \isavar{G}\ {\isacharparenleft}{\kern0pt}\isaconst{sitEq}\ \isavar{t}\ \isavar{s}{\isacharparenright}{\kern0pt}}%
}%
\SNIP{SIGA-Paper-Statements:thm:sit-eq-trans-0}{%
\isakeywordONE{thm}\isamarkupfalse%
\ sit{\isacharunderscore}{\kern0pt}eq{\isacharunderscore}{\kern0pt}trans%
\isanewline%
}%
\SNIP{SIGA-Paper-Statements:thm:sit-eq-trans-1}{%
\isa{{\isasymlbrakk}\isaconst{sit{\isacharunderscore}{\kern0pt}derives}\ \isavar{S}\ \isavar{D}\ \isavar{G}\ {\isacharparenleft}{\kern0pt}\isaconst{sitEq}\ \isavar{s}\ \isavar{t}{\isacharparenright}{\kern0pt}{\isacharsemicolon}{\kern0pt}\ \isaconst{sit{\isacharunderscore}{\kern0pt}derives}\ \isavar{S}\ \isavar{D}\ \isavar{G}\ {\isacharparenleft}{\kern0pt}\isaconst{sitEq}\ \isavar{t}\ \isavar{u}{\isacharparenright}{\kern0pt}{\isacharsemicolon}{\kern0pt}\ \isaconst{sit{\isacharunderscore}{\kern0pt}tvars}\ \isavar{D}\ \isavar{s}{\isasymrbrakk}\ {\isasymLongrightarrow}\ \isaconst{sit{\isacharunderscore}{\kern0pt}derives}\ \isavar{S}\ \isavar{D}\ \isavar{G}\ {\isacharparenleft}{\kern0pt}\isaconst{sitEq}\ \isavar{s}\ \isavar{u}{\isacharparenright}{\kern0pt}}%
}%
\SNIP{SIGA-Paper-Statements:thm:sit-eq-congS-0}{%
\isakeywordONE{thm}\isamarkupfalse%
\ sit{\isacharunderscore}{\kern0pt}eq{\isacharunderscore}{\kern0pt}congS%
\isanewline%
}%
\SNIP{SIGA-Paper-Statements:thm:sit-eq-congS-1}{%
\isa{{\isasymlbrakk}\isaconst{sit{\isacharunderscore}{\kern0pt}derives}\ \isavar{S}\ \isavar{D}\ \isavar{G}\ {\isacharparenleft}{\kern0pt}\isaconst{sitEq}\ \isavar{s}\ \isavar{t}{\isacharparenright}{\kern0pt}{\isacharsemicolon}{\kern0pt}\ \isaconst{sit{\isacharunderscore}{\kern0pt}tvars}\ \isavar{D}\ \isavar{s}{\isasymrbrakk}\ {\isasymLongrightarrow}\ \isaconst{sit{\isacharunderscore}{\kern0pt}derives}\ \isavar{S}\ \isavar{D}\ \isavar{G}\ {\isacharparenleft}{\kern0pt}\isaconst{sitEq}\ {\isacharparenleft}{\kern0pt}\isaconst{sitS}\ \isavar{s}{\isacharparenright}{\kern0pt}\ {\isacharparenleft}{\kern0pt}\isaconst{sitS}\ \isavar{t}{\isacharparenright}{\kern0pt}{\isacharparenright}{\kern0pt}}%
}%
\SNIP{SIGA-Paper-Statements:thm:sit-eq-congC-0}{%
\isakeywordONE{thm}\isamarkupfalse%
\ sit{\isacharunderscore}{\kern0pt}eq{\isacharunderscore}{\kern0pt}congC%
\isanewline%
}%
\SNIP{SIGA-Paper-Statements:thm:sit-eq-congC-1}{%
\isa{{\isasymlbrakk}\isaconst{sit{\isacharunderscore}{\kern0pt}derives}\ \isavar{S}\ \isavar{D}\ \isavar{G}\ {\isacharparenleft}{\kern0pt}\isaconst{sitEq}\ \isavar{a}\ \isavar{a{\isacharprime}{\kern0pt}}{\isacharparenright}{\kern0pt}{\isacharsemicolon}{\kern0pt}\ \isaconst{sit{\isacharunderscore}{\kern0pt}derives}\ \isavar{S}\ \isavar{D}\ \isavar{G}\ {\isacharparenleft}{\kern0pt}\isaconst{sitEq}\ \isavar{b}\ \isavar{b{\isacharprime}{\kern0pt}}{\isacharparenright}{\kern0pt}{\isacharsemicolon}{\kern0pt}\ \isaconst{sit{\isacharunderscore}{\kern0pt}tvars}\ \isavar{D}\ \isavar{a}{\isacharsemicolon}{\kern0pt}\ \isaconst{sit{\isacharunderscore}{\kern0pt}tvars}\ \isavar{D}\ \isavar{b}{\isacharsemicolon}{\kern0pt}\ \isaconst{sit{\isacharunderscore}{\kern0pt}tvars}\ \isavar{D}\ \isavar{a{\isacharprime}{\kern0pt}}{\isasymrbrakk}\ {\isasymLongrightarrow}\ \isaconst{sit{\isacharunderscore}{\kern0pt}derives}\ \isavar{S}\ \isavar{D}\ \isavar{G}\ {\isacharparenleft}{\kern0pt}\isaconst{sitEq}\ {\isacharparenleft}{\kern0pt}\isaconst{sitC}\ \isavar{f}\ \isavar{a}\ \isavar{b}{\isacharparenright}{\kern0pt}\ {\isacharparenleft}{\kern0pt}\isaconst{sitC}\ \isavar{f}\ \isavar{a{\isacharprime}{\kern0pt}}\ \isavar{b{\isacharprime}{\kern0pt}}{\isacharparenright}{\kern0pt}{\isacharparenright}{\kern0pt}}%
}%
\SNIP{SIGA-Paper-Statements:thm:sit-eq-cong-tm-0}{%
\isakeywordONE{thm}\isamarkupfalse%
\ sit{\isacharunderscore}{\kern0pt}eq{\isacharunderscore}{\kern0pt}cong{\isacharunderscore}{\kern0pt}tm%
\isanewline%
}%
\SNIP{SIGA-Paper-Statements:thm:sit-eq-cong-tm-1}{%
\isa{{\isasymlbrakk}\isaconst{sit{\isacharunderscore}{\kern0pt}derives}\ \isavar{S}\ \isavar{D}\ \isavar{G}\ {\isacharparenleft}{\kern0pt}\isaconst{sitEq}\ \isavar{s}\ \isavar{t}{\isacharparenright}{\kern0pt}{\isacharsemicolon}{\kern0pt}\ \isaconst{sit{\isacharunderscore}{\kern0pt}tvars}\ \isavar{D}\ \isavar{s}{\isacharsemicolon}{\kern0pt}\ {\isasymforall}\isabound{v}{\isasymin}\isaconst{set}\ {\isacharparenleft}{\kern0pt}\isaconst{sit{\isacharunderscore}{\kern0pt}fvt}\ \isavar{u}{\isacharparenright}{\kern0pt}{\isachardot}{\kern0pt}\ \isabound{v}\ {\isasymnoteq}\ \isavar{x}\ {\isasymlongrightarrow}\ \isabound{v}\ {\isacharbar}{\kern0pt}{\isasymin}{\isacharbar}{\kern0pt}\ \isavar{D}{\isasymrbrakk}\ {\isasymLongrightarrow}\ \isaconst{sit{\isacharunderscore}{\kern0pt}derives}\ \isavar{S}\ \isavar{D}\ \isavar{G}\ {\isacharparenleft}{\kern0pt}\isaconst{sitEq}\ {\isacharparenleft}{\kern0pt}\isaconst{sit{\isacharunderscore}{\kern0pt}subt}\ {\isacharparenleft}{\kern0pt}\isaconst{sit{\isacharunderscore}{\kern0pt}sg}\ \isavar{x}\ \isavar{s}{\isacharparenright}{\kern0pt}\ \isavar{u}{\isacharparenright}{\kern0pt}\ {\isacharparenleft}{\kern0pt}\isaconst{sit{\isacharunderscore}{\kern0pt}subt}\ {\isacharparenleft}{\kern0pt}\isaconst{sit{\isacharunderscore}{\kern0pt}sg}\ \isavar{x}\ \isavar{t}{\isacharparenright}{\kern0pt}\ \isavar{u}{\isacharparenright}{\kern0pt}{\isacharparenright}{\kern0pt}}%
}%
\SNIP{SIGA-Paper-Statements:thm:sit-eq-replB-0}{%
\isakeywordONE{thm}\isamarkupfalse%
\ sit{\isacharunderscore}{\kern0pt}eq{\isacharunderscore}{\kern0pt}replB%
\isanewline%
}%
\SNIP{SIGA-Paper-Statements:thm:sit-eq-replB-1}{%
\isa{{\isasymlbrakk}\isaconst{sit{\isacharunderscore}{\kern0pt}derives}\ \isavar{S}\ \isavar{D}\ \isavar{G}\ {\isacharparenleft}{\kern0pt}\isaconst{sitEq}\ \isavar{s}\ \isavar{t}{\isacharparenright}{\kern0pt}{\isacharsemicolon}{\kern0pt}\ \isaconst{sit{\isacharunderscore}{\kern0pt}derives}\ \isavar{S}\ \isavar{D}\ \isavar{G}\ {\isacharparenleft}{\kern0pt}\isaconst{sit{\isacharunderscore}{\kern0pt}sub}\ {\isacharparenleft}{\kern0pt}\isaconst{sit{\isacharunderscore}{\kern0pt}sg}\ \isavar{x}\ \isavar{t}{\isacharparenright}{\kern0pt}\ \isavar{A}{\isacharparenright}{\kern0pt}{\isacharsemicolon}{\kern0pt}\ \isaconst{sit{\isacharunderscore}{\kern0pt}tvars}\ \isavar{D}\ \isavar{s}{\isacharsemicolon}{\kern0pt}\ \isaconst{sit{\isacharunderscore}{\kern0pt}wf}\ \isavar{S}\ \isavar{A}{\isacharsemicolon}{\kern0pt}\ {\isasymforall}\isabound{v}{\isasymin}\isaconst{set}\ {\isacharparenleft}{\kern0pt}\isaconst{sit{\isacharunderscore}{\kern0pt}fvs}\ \isavar{A}{\isacharparenright}{\kern0pt}{\isachardot}{\kern0pt}\ \isabound{v}\ {\isasymnoteq}\ \isavar{x}\ {\isasymlongrightarrow}\ \isabound{v}\ {\isacharbar}{\kern0pt}{\isasymin}{\isacharbar}{\kern0pt}\ \isavar{D}{\isasymrbrakk}\ {\isasymLongrightarrow}\ \isaconst{sit{\isacharunderscore}{\kern0pt}derives}\ \isavar{S}\ \isavar{D}\ \isavar{G}\ {\isacharparenleft}{\kern0pt}\isaconst{sit{\isacharunderscore}{\kern0pt}sub}\ {\isacharparenleft}{\kern0pt}\isaconst{sit{\isacharunderscore}{\kern0pt}sg}\ \isavar{x}\ \isavar{s}{\isacharparenright}{\kern0pt}\ \isavar{A}{\isacharparenright}{\kern0pt}}%
}%
\SNIP{SIGA-Paper-Statements:thm:sit-derives-ok-0}{%
\isakeywordONE{thm}\isamarkupfalse%
\ sit{\isacharunderscore}{\kern0pt}derives{\isacharunderscore}{\kern0pt}ok%
\isanewline%
}%
\SNIP{SIGA-Paper-Statements:thm:sit-derives-ok-1}{%
\isa{{\isasymlbrakk}\isaconst{sit{\isacharunderscore}{\kern0pt}spec{\isacharunderscore}{\kern0pt}ok}\ \isavar{S}{\isacharsemicolon}{\kern0pt}\ \isaconst{sit{\isacharunderscore}{\kern0pt}derives}\ \isavar{S}\ \isavar{D}\ \isavar{G}\ \isavar{C}{\isacharsemicolon}{\kern0pt}\ {\isasymforall}\isabound{A}{\isachardot}{\kern0pt}\ \isabound{A}\ {\isacharbar}{\kern0pt}{\isasymin}{\isacharbar}{\kern0pt}\ \isavar{G}\ {\isasymlongrightarrow}\ \isaconst{sit{\isacharunderscore}{\kern0pt}ok}\ \isavar{S}\ \isavar{D}\ \isabound{A}{\isasymrbrakk}\ {\isasymLongrightarrow}\ \isaconst{sit{\isacharunderscore}{\kern0pt}ok}\ \isavar{S}\ \isavar{D}\ \isavar{C}}%
}%
\SNIP{SIGA-Paper-Statements:context:rga+58-0}{%
\isakeywordONE{context}\isamarkupfalse%
\ rga%
}%
\SNIP{SIGA-Paper-Statements:thm:sit-W-eq-0}{%
\isakeywordONE{thm}\isamarkupfalse%
\ sit{\isacharunderscore}{\kern0pt}W{\isacharunderscore}{\kern0pt}eq%
\isanewline%
}%
\SNIP{SIGA-Paper-Statements:thm:sit-W-eq-1}{%
\isa{{\isasymlbrakk}\isaconst{sit{\isacharunderscore}{\kern0pt}spec{\isacharunderscore}{\kern0pt}ok}\ \isavar{S}{\isacharsemicolon}{\kern0pt}\ \isavar{i}\ {\isacharless}{\kern0pt}\ \isaconst{length}\ \isavar{S}{\isasymrbrakk}\ {\isasymLongrightarrow}\ \isaconst{sit{\isacharunderscore}{\kern0pt}W}\ \isavar{S}\ \isavar{i}\ {\isacharequal}{\kern0pt}\ \isaconst{sgf{\isacharunderscore}{\kern0pt}Gfix}\ {\isacharparenleft}{\kern0pt}\isaconst{sit{\isacharunderscore}{\kern0pt}Phi}\ {\isacharparenleft}{\kern0pt}\isaconst{sit{\isacharunderscore}{\kern0pt}W}\ \isavar{S}{\isacharparenright}{\kern0pt}\ {\isacharparenleft}{\kern0pt}\isaconst{fst}\ {\isacharparenleft}{\kern0pt}\isavar{S}\ {\isacharbang}{\kern0pt}\ \isavar{i}{\isacharparenright}{\kern0pt}{\isacharparenright}{\kern0pt}\ {\isacharparenleft}{\kern0pt}\isaconst{snd}\ {\isacharparenleft}{\kern0pt}\isavar{S}\ {\isacharbang}{\kern0pt}\ \isavar{i}{\isacharparenright}{\kern0pt}{\isacharparenright}{\kern0pt}{\isacharparenright}{\kern0pt}}%
}%
\SNIP{SIGA-Paper-Statements:thm:sit-W-ok-0}{%
\isakeywordONE{thm}\isamarkupfalse%
\ sit{\isacharunderscore}{\kern0pt}W{\isacharunderscore}{\kern0pt}ok%
\isanewline%
}%
\SNIP{SIGA-Paper-Statements:thm:sit-W-ok-1}{%
\isa{\isaconst{sit{\isacharunderscore}{\kern0pt}spec{\isacharunderscore}{\kern0pt}ok}\ \isavar{S}\ {\isasymLongrightarrow}\ \isaconst{sit{\isacharunderscore}{\kern0pt}Wok}\ {\isacharparenleft}{\kern0pt}\isaconst{sit{\isacharunderscore}{\kern0pt}W}\ \isavar{S}{\isacharparenright}{\kern0pt}}%
}%
\SNIP{SIGA-Paper-Statements:thm:sit-Phi-pos-0}{%
\isakeywordONE{thm}\isamarkupfalse%
\ sit{\isacharunderscore}{\kern0pt}Phi{\isacharunderscore}{\kern0pt}pos%
\isanewline%
}%
\SNIP{SIGA-Paper-Statements:thm:sit-Phi-pos-1}{%
\isa{{\isasymlbrakk}\isaconst{sit{\isacharunderscore}{\kern0pt}Wok}\ \isavar{Ws}{\isacharsemicolon}{\kern0pt}\ \isaconst{set}\ {\isacharparenleft}{\kern0pt}\isaconst{sit{\isacharunderscore}{\kern0pt}fvs}\ \isavar{A}{\isacharparenright}{\kern0pt}\ {\isasymsubseteq}\ {\isacharbraceleft}{\kern0pt}{\isadigit{0}}{\isacharbraceright}{\kern0pt}{\isacharsemicolon}{\kern0pt}\ \isaconst{set}\ {\isacharparenleft}{\kern0pt}\isaconst{sit{\isacharunderscore}{\kern0pt}fvs}\ \isavar{R}{\isacharparenright}{\kern0pt}\ {\isasymsubseteq}\ {\isacharbraceleft}{\kern0pt}{\isadigit{0}}{\isacharcomma}{\kern0pt}\ {\isadigit{1}}{\isacharbraceright}{\kern0pt}{\isasymrbrakk}\ {\isasymLongrightarrow}\ \isaconst{sri{\isacharunderscore}{\kern0pt}tab{\isachardot}{\kern0pt}sgf{\isacharunderscore}{\kern0pt}pos}\ \isaconst{rku{\isacharunderscore}{\kern0pt}E}\ \isaconst{rku{\isacharunderscore}{\kern0pt}ar}\ {\isadigit{1}}\ {\isacharparenleft}{\kern0pt}\isaconst{sit{\isacharunderscore}{\kern0pt}Phi}\ \isavar{Ws}\ \isavar{A}\ \isavar{R}{\isacharparenright}{\kern0pt}}%
}%
\SNIP{SIGA-Paper-Statements:thm:sit-unfold-0}{%
\isakeywordONE{thm}\isamarkupfalse%
\ sit{\isacharunderscore}{\kern0pt}unfold%
\isanewline%
}%
\SNIP{SIGA-Paper-Statements:thm:sit-unfold-1}{%
\isa{{\isasymlbrakk}\isaconst{sit{\isacharunderscore}{\kern0pt}Wok}\ \isavar{Ws}{\isacharsemicolon}{\kern0pt}\ \isaconst{set}\ {\isacharparenleft}{\kern0pt}\isaconst{sit{\isacharunderscore}{\kern0pt}fvs}\ \isavar{A}{\isacharparenright}{\kern0pt}\ {\isasymsubseteq}\ {\isacharbraceleft}{\kern0pt}{\isadigit{0}}{\isacharbraceright}{\kern0pt}{\isacharsemicolon}{\kern0pt}\ \isaconst{set}\ {\isacharparenleft}{\kern0pt}\isaconst{sit{\isacharunderscore}{\kern0pt}fvs}\ \isavar{R}{\isacharparenright}{\kern0pt}\ {\isasymsubseteq}\ {\isacharbraceleft}{\kern0pt}{\isadigit{0}}{\isacharcomma}{\kern0pt}\ {\isadigit{1}}{\isacharbraceright}{\kern0pt}{\isasymrbrakk}\ {\isasymLongrightarrow}\ \isaconst{bsub}\ \isavar{x}\ {\isacharparenleft}{\kern0pt}\isaconst{sgf{\isacharunderscore}{\kern0pt}asub}\ \isavar{Q}\ {\isacharparenleft}{\kern0pt}\isaconst{sit{\isacharunderscore}{\kern0pt}Phi}\ \isavar{Ws}\ \isavar{A}\ \isavar{R}{\isacharparenright}{\kern0pt}{\isacharparenright}{\kern0pt}\ {\isacharequal}{\kern0pt}\ \isaconst{sit{\isacharunderscore}{\kern0pt}Bd}\ \isavar{Ws}\ \isavar{A}\ \isavar{R}\ \isavar{x}\ \isavar{Q}}%
}%
\SNIP{SIGA-Paper-Statements:thm:sit-body-id-0}{%
\isakeywordONE{thm}\isamarkupfalse%
\ sit{\isacharunderscore}{\kern0pt}body{\isacharunderscore}{\kern0pt}id%
\isanewline%
}%
\SNIP{SIGA-Paper-Statements:thm:sit-body-id-1}{%
\isa{{\isasymlbrakk}\isaconst{sit{\isacharunderscore}{\kern0pt}spec{\isacharunderscore}{\kern0pt}ok}\ \isavar{S}{\isacharsemicolon}{\kern0pt}\ \isavar{i}\ {\isacharless}{\kern0pt}\ \isaconst{length}\ \isavar{S}{\isasymrbrakk}\ {\isasymLongrightarrow}\ \isaconst{sit{\isacharunderscore}{\kern0pt}tr}\ {\isacharparenleft}{\kern0pt}\isaconst{sit{\isacharunderscore}{\kern0pt}W}\ \isavar{S}{\isacharparenright}{\kern0pt}\ {\isacharparenleft}{\kern0pt}\isaconst{sit{\isacharunderscore}{\kern0pt}cloF}\ {\isacharparenleft}{\kern0pt}\isaconst{fst}\ {\isacharparenleft}{\kern0pt}\isavar{S}\ {\isacharbang}{\kern0pt}\ \isavar{i}{\isacharparenright}{\kern0pt}{\isacharparenright}{\kern0pt}\ {\isacharparenleft}{\kern0pt}\isaconst{snd}\ {\isacharparenleft}{\kern0pt}\isavar{S}\ {\isacharbang}{\kern0pt}\ \isavar{i}{\isacharparenright}{\kern0pt}{\isacharparenright}{\kern0pt}\ {\isacharparenleft}{\kern0pt}\isaconst{sitP}\ \isavar{i}\ {\isacharparenleft}{\kern0pt}\isaconst{sitV}\ {\isadigit{0}}{\isacharparenright}{\kern0pt}{\isacharparenright}{\kern0pt}{\isacharparenright}{\kern0pt}\ {\isacharequal}{\kern0pt}\ \isaconst{bsub}\ \isactrlbold v\isactrlsub {\isadigit{0}}\ {\isacharparenleft}{\kern0pt}\isaconst{sgf{\isacharunderscore}{\kern0pt}asub}\ {\isacharparenleft}{\kern0pt}\isaconst{sit{\isacharunderscore}{\kern0pt}W}\ \isavar{S}\ \isavar{i}{\isacharparenright}{\kern0pt}\ {\isacharparenleft}{\kern0pt}\isaconst{sit{\isacharunderscore}{\kern0pt}Phi}\ {\isacharparenleft}{\kern0pt}\isaconst{sit{\isacharunderscore}{\kern0pt}W}\ \isavar{S}{\isacharparenright}{\kern0pt}\ {\isacharparenleft}{\kern0pt}\isaconst{fst}\ {\isacharparenleft}{\kern0pt}\isavar{S}\ {\isacharbang}{\kern0pt}\ \isavar{i}{\isacharparenright}{\kern0pt}{\isacharparenright}{\kern0pt}\ {\isacharparenleft}{\kern0pt}\isaconst{snd}\ {\isacharparenleft}{\kern0pt}\isavar{S}\ {\isacharbang}{\kern0pt}\ \isavar{i}{\isacharparenright}{\kern0pt}{\isacharparenright}{\kern0pt}{\isacharparenright}{\kern0pt}{\isacharparenright}{\kern0pt}}%
}%
\SNIP{SIGA-Paper-Statements:thm:sit-tr-subst-0}{%
\isakeywordONE{thm}\isamarkupfalse%
\ sit{\isacharunderscore}{\kern0pt}tr{\isacharunderscore}{\kern0pt}subst%
\isanewline%
}%
\SNIP{SIGA-Paper-Statements:thm:sit-tr-subst-1}{%
\isa{{\isasymlbrakk}\isaconst{sit{\isacharunderscore}{\kern0pt}Wok}\ \isavar{Ws}{\isacharsemicolon}{\kern0pt}\ \isaconst{wfcW}\ {\isacharparenleft}{\kern0pt}\isaconst{wftx}\ \isaconst{rku{\isacharunderscore}{\kern0pt}E}{\isacharparenright}{\kern0pt}\ \isavar{{\isasymGamma}}{\isacharsemicolon}{\kern0pt}\ {\isasymforall}\isabound{v}{\isasymin}\isaconst{set}\ {\isacharparenleft}{\kern0pt}\isaconst{sit{\isacharunderscore}{\kern0pt}fvs}\ \isavar{A}{\isacharparenright}{\kern0pt}{\isachardot}{\kern0pt}\ \isaconst{prf{\isacharunderscore}{\kern0pt}derives{\isachardot}{\kern0pt}entails}\ {\isacharparenleft}{\kern0pt}\isaconst{sri{\isacharunderscore}{\kern0pt}host{\isachardot}{\kern0pt}sri{\isacharunderscore}{\kern0pt}derives}\ \isaconst{rku{\isacharunderscore}{\kern0pt}E}\ \isaconst{rku{\isacharunderscore}{\kern0pt}ar}\ \isaconst{rku{\isacharunderscore}{\kern0pt}ante}\ {\isacharparenleft}{\kern0pt}\isaconst{sri{\isacharunderscore}{\kern0pt}tab{\isachardot}{\kern0pt}sgf{\isacharunderscore}{\kern0pt}gfix}\ \isaconst{rku{\isacharunderscore}{\kern0pt}E}\ \isaconst{rku{\isacharunderscore}{\kern0pt}ar}{\isacharparenright}{\kern0pt}\ {\isacharparenleft}{\kern0pt}{\isasymlambda}{\isacharunderscore}{\kern0pt}\ {\isacharunderscore}{\kern0pt}{\isachardot}{\kern0pt}\ {\isacharbrackleft}{\kern0pt}{\isacharbrackright}{\kern0pt}{\isacharparenright}{\kern0pt}{\isacharparenright}{\kern0pt}\ \isavar{{\isasymGamma}}\ {\isacharparenleft}{\kern0pt}\isaconst{sit{\isacharunderscore}{\kern0pt}trt}\ {\isacharparenleft}{\kern0pt}\isavar{{\isasymsigma}}\ \isabound{v}{\isacharparenright}{\kern0pt}\ \isactrlbold N{\isacharparenright}{\kern0pt}{\isacharsemicolon}{\kern0pt}\ {\isasymforall}\isabound{w}{\isasymin}\isaconst{set}\ {\isacharparenleft}{\kern0pt}\isaconst{sit{\isacharunderscore}{\kern0pt}fvs}\ {\isacharparenleft}{\kern0pt}\isaconst{sit{\isacharunderscore}{\kern0pt}sub}\ \isavar{{\isasymsigma}}\ \isavar{A}{\isacharparenright}{\kern0pt}{\isacharparenright}{\kern0pt}{\isachardot}{\kern0pt}\ \isaconst{prf{\isacharunderscore}{\kern0pt}derives{\isachardot}{\kern0pt}entails}\ {\isacharparenleft}{\kern0pt}\isaconst{sri{\isacharunderscore}{\kern0pt}host{\isachardot}{\kern0pt}sri{\isacharunderscore}{\kern0pt}derives}\ \isaconst{rku{\isacharunderscore}{\kern0pt}E}\ \isaconst{rku{\isacharunderscore}{\kern0pt}ar}\ \isaconst{rku{\isacharunderscore}{\kern0pt}ante}\ {\isacharparenleft}{\kern0pt}\isaconst{sri{\isacharunderscore}{\kern0pt}tab{\isachardot}{\kern0pt}sgf{\isacharunderscore}{\kern0pt}gfix}\ \isaconst{rku{\isacharunderscore}{\kern0pt}E}\ \isaconst{rku{\isacharunderscore}{\kern0pt}ar}{\isacharparenright}{\kern0pt}\ {\isacharparenleft}{\kern0pt}{\isasymlambda}{\isacharunderscore}{\kern0pt}\ {\isacharunderscore}{\kern0pt}{\isachardot}{\kern0pt}\ {\isacharbrackleft}{\kern0pt}{\isacharbrackright}{\kern0pt}{\isacharparenright}{\kern0pt}{\isacharparenright}{\kern0pt}\ \isavar{{\isasymGamma}}\ {\isacharparenleft}{\kern0pt}\isaconst{trmVar}\ \isabound{w}\ \isactrlbold N{\isacharparenright}{\kern0pt}{\isasymrbrakk}\ {\isasymLongrightarrow}\ \isaconst{prf{\isacharunderscore}{\kern0pt}derives{\isachardot}{\kern0pt}entails}\ {\isacharparenleft}{\kern0pt}\isaconst{sri{\isacharunderscore}{\kern0pt}host{\isachardot}{\kern0pt}sri{\isacharunderscore}{\kern0pt}derives}\ \isaconst{rku{\isacharunderscore}{\kern0pt}E}\ \isaconst{rku{\isacharunderscore}{\kern0pt}ar}\ \isaconst{rku{\isacharunderscore}{\kern0pt}ante}\ {\isacharparenleft}{\kern0pt}\isaconst{sri{\isacharunderscore}{\kern0pt}tab{\isachardot}{\kern0pt}sgf{\isacharunderscore}{\kern0pt}gfix}\ \isaconst{rku{\isacharunderscore}{\kern0pt}E}\ \isaconst{rku{\isacharunderscore}{\kern0pt}ar}{\isacharparenright}{\kern0pt}\ {\isacharparenleft}{\kern0pt}{\isasymlambda}{\isacharunderscore}{\kern0pt}\ {\isacharunderscore}{\kern0pt}{\isachardot}{\kern0pt}\ {\isacharbrackleft}{\kern0pt}{\isacharbrackright}{\kern0pt}{\isacharparenright}{\kern0pt}{\isacharparenright}{\kern0pt}\ \isavar{{\isasymGamma}}\ {\isacharparenleft}{\kern0pt}\isaconst{trm{\isacharunderscore}{\kern0pt}subf}\ {\isacharparenleft}{\kern0pt}{\isasymlambda}\isabound{v}{\isachardot}{\kern0pt}\ \isaconst{sit{\isacharunderscore}{\kern0pt}trt}\ {\isacharparenleft}{\kern0pt}\isavar{{\isasymsigma}}\ \isabound{v}{\isacharparenright}{\kern0pt}{\isacharparenright}{\kern0pt}\ {\isacharparenleft}{\kern0pt}\isaconst{sit{\isacharunderscore}{\kern0pt}tr}\ \isavar{Ws}\ \isavar{A}{\isacharparenright}{\kern0pt}{\isacharparenright}{\kern0pt}\ {\isacharequal}{\kern0pt}\ \isaconst{prf{\isacharunderscore}{\kern0pt}derives{\isachardot}{\kern0pt}entails}\ {\isacharparenleft}{\kern0pt}\isaconst{sri{\isacharunderscore}{\kern0pt}host{\isachardot}{\kern0pt}sri{\isacharunderscore}{\kern0pt}derives}\ \isaconst{rku{\isacharunderscore}{\kern0pt}E}\ \isaconst{rku{\isacharunderscore}{\kern0pt}ar}\ \isaconst{rku{\isacharunderscore}{\kern0pt}ante}\ {\isacharparenleft}{\kern0pt}\isaconst{sri{\isacharunderscore}{\kern0pt}tab{\isachardot}{\kern0pt}sgf{\isacharunderscore}{\kern0pt}gfix}\ \isaconst{rku{\isacharunderscore}{\kern0pt}E}\ \isaconst{rku{\isacharunderscore}{\kern0pt}ar}{\isacharparenright}{\kern0pt}\ {\isacharparenleft}{\kern0pt}{\isasymlambda}{\isacharunderscore}{\kern0pt}\ {\isacharunderscore}{\kern0pt}{\isachardot}{\kern0pt}\ {\isacharbrackleft}{\kern0pt}{\isacharbrackright}{\kern0pt}{\isacharparenright}{\kern0pt}{\isacharparenright}{\kern0pt}\ \isavar{{\isasymGamma}}\ {\isacharparenleft}{\kern0pt}\isaconst{sit{\isacharunderscore}{\kern0pt}tr}\ \isavar{Ws}\ {\isacharparenleft}{\kern0pt}\isaconst{sit{\isacharunderscore}{\kern0pt}sub}\ \isavar{{\isasymsigma}}\ \isavar{A}{\isacharparenright}{\kern0pt}{\isacharparenright}{\kern0pt}}%
}%
\SNIP{SIGA-Paper-Statements:thm:sit-tr-s0-0}{%
\isakeywordONE{thm}\isamarkupfalse%
\ sit{\isacharunderscore}{\kern0pt}tr{\isacharunderscore}{\kern0pt}s{\isadigit{0}}%
\isanewline%
}%
\SNIP{SIGA-Paper-Statements:thm:sit-tr-s0-1}{%
\isa{{\isasymlbrakk}\isaconst{sit{\isacharunderscore}{\kern0pt}Wok}\ \isavar{Ws}{\isacharsemicolon}{\kern0pt}\ \isaconst{wfcW}\ {\isacharparenleft}{\kern0pt}\isaconst{wftx}\ \isaconst{rku{\isacharunderscore}{\kern0pt}E}{\isacharparenright}{\kern0pt}\ \isavar{{\isasymGamma}}{\isacharsemicolon}{\kern0pt}\ \isaconst{prf{\isacharunderscore}{\kern0pt}derives{\isachardot}{\kern0pt}entails}\ {\isacharparenleft}{\kern0pt}\isaconst{sri{\isacharunderscore}{\kern0pt}host{\isachardot}{\kern0pt}sri{\isacharunderscore}{\kern0pt}derives}\ \isaconst{rku{\isacharunderscore}{\kern0pt}E}\ \isaconst{rku{\isacharunderscore}{\kern0pt}ar}\ \isaconst{rku{\isacharunderscore}{\kern0pt}ante}\ {\isacharparenleft}{\kern0pt}\isaconst{sri{\isacharunderscore}{\kern0pt}tab{\isachardot}{\kern0pt}sgf{\isacharunderscore}{\kern0pt}gfix}\ \isaconst{rku{\isacharunderscore}{\kern0pt}E}\ \isaconst{rku{\isacharunderscore}{\kern0pt}ar}{\isacharparenright}{\kern0pt}\ {\isacharparenleft}{\kern0pt}{\isasymlambda}{\isacharunderscore}{\kern0pt}\ {\isacharunderscore}{\kern0pt}{\isachardot}{\kern0pt}\ {\isacharbrackleft}{\kern0pt}{\isacharbrackright}{\kern0pt}{\isacharparenright}{\kern0pt}{\isacharparenright}{\kern0pt}\ \isavar{{\isasymGamma}}\ {\isacharparenleft}{\kern0pt}\isaconst{sit{\isacharunderscore}{\kern0pt}trt}\ \isavar{t}\ \isactrlbold N{\isacharparenright}{\kern0pt}{\isacharsemicolon}{\kern0pt}\ {\isasymforall}\isabound{k}{\isachardot}{\kern0pt}\ \isaconst{Suc}\ \isabound{k}\ {\isasymin}\ \isaconst{set}\ {\isacharparenleft}{\kern0pt}\isaconst{sit{\isacharunderscore}{\kern0pt}fvs}\ \isavar{A}{\isacharparenright}{\kern0pt}\ {\isasymlongrightarrow}\ \isaconst{prf{\isacharunderscore}{\kern0pt}derives{\isachardot}{\kern0pt}entails}\ {\isacharparenleft}{\kern0pt}\isaconst{sri{\isacharunderscore}{\kern0pt}host{\isachardot}{\kern0pt}sri{\isacharunderscore}{\kern0pt}derives}\ \isaconst{rku{\isacharunderscore}{\kern0pt}E}\ \isaconst{rku{\isacharunderscore}{\kern0pt}ar}\ \isaconst{rku{\isacharunderscore}{\kern0pt}ante}\ {\isacharparenleft}{\kern0pt}\isaconst{sri{\isacharunderscore}{\kern0pt}tab{\isachardot}{\kern0pt}sgf{\isacharunderscore}{\kern0pt}gfix}\ \isaconst{rku{\isacharunderscore}{\kern0pt}E}\ \isaconst{rku{\isacharunderscore}{\kern0pt}ar}{\isacharparenright}{\kern0pt}\ {\isacharparenleft}{\kern0pt}{\isasymlambda}{\isacharunderscore}{\kern0pt}\ {\isacharunderscore}{\kern0pt}{\isachardot}{\kern0pt}\ {\isacharbrackleft}{\kern0pt}{\isacharbrackright}{\kern0pt}{\isacharparenright}{\kern0pt}{\isacharparenright}{\kern0pt}\ \isavar{{\isasymGamma}}\ {\isacharparenleft}{\kern0pt}\isaconst{trmVar}\ \isabound{k}\ \isactrlbold N{\isacharparenright}{\kern0pt}{\isacharsemicolon}{\kern0pt}\ {\isasymforall}\isabound{v}{\isasymin}\isaconst{set}\ {\isacharparenleft}{\kern0pt}\isaconst{sit{\isacharunderscore}{\kern0pt}fvs}\ {\isacharparenleft}{\kern0pt}\isaconst{sit{\isacharunderscore}{\kern0pt}sub}\ {\isacharparenleft}{\kern0pt}\isaconst{sit{\isacharunderscore}{\kern0pt}s{\isadigit{0}}}\ \isavar{t}{\isacharparenright}{\kern0pt}\ \isavar{A}{\isacharparenright}{\kern0pt}{\isacharparenright}{\kern0pt}{\isachardot}{\kern0pt}\ \isaconst{prf{\isacharunderscore}{\kern0pt}derives{\isachardot}{\kern0pt}entails}\ {\isacharparenleft}{\kern0pt}\isaconst{sri{\isacharunderscore}{\kern0pt}host{\isachardot}{\kern0pt}sri{\isacharunderscore}{\kern0pt}derives}\ \isaconst{rku{\isacharunderscore}{\kern0pt}E}\ \isaconst{rku{\isacharunderscore}{\kern0pt}ar}\ \isaconst{rku{\isacharunderscore}{\kern0pt}ante}\ {\isacharparenleft}{\kern0pt}\isaconst{sri{\isacharunderscore}{\kern0pt}tab{\isachardot}{\kern0pt}sgf{\isacharunderscore}{\kern0pt}gfix}\ \isaconst{rku{\isacharunderscore}{\kern0pt}E}\ \isaconst{rku{\isacharunderscore}{\kern0pt}ar}{\isacharparenright}{\kern0pt}\ {\isacharparenleft}{\kern0pt}{\isasymlambda}{\isacharunderscore}{\kern0pt}\ {\isacharunderscore}{\kern0pt}{\isachardot}{\kern0pt}\ {\isacharbrackleft}{\kern0pt}{\isacharbrackright}{\kern0pt}{\isacharparenright}{\kern0pt}{\isacharparenright}{\kern0pt}\ \isavar{{\isasymGamma}}\ {\isacharparenleft}{\kern0pt}\isaconst{trmVar}\ \isabound{v}\ \isactrlbold N{\isacharparenright}{\kern0pt}{\isasymrbrakk}\ {\isasymLongrightarrow}\ \isaconst{prf{\isacharunderscore}{\kern0pt}derives{\isachardot}{\kern0pt}entails}\ {\isacharparenleft}{\kern0pt}\isaconst{sri{\isacharunderscore}{\kern0pt}host{\isachardot}{\kern0pt}sri{\isacharunderscore}{\kern0pt}derives}\ \isaconst{rku{\isacharunderscore}{\kern0pt}E}\ \isaconst{rku{\isacharunderscore}{\kern0pt}ar}\ \isaconst{rku{\isacharunderscore}{\kern0pt}ante}\ {\isacharparenleft}{\kern0pt}\isaconst{sri{\isacharunderscore}{\kern0pt}tab{\isachardot}{\kern0pt}sgf{\isacharunderscore}{\kern0pt}gfix}\ \isaconst{rku{\isacharunderscore}{\kern0pt}E}\ \isaconst{rku{\isacharunderscore}{\kern0pt}ar}{\isacharparenright}{\kern0pt}\ {\isacharparenleft}{\kern0pt}{\isasymlambda}{\isacharunderscore}{\kern0pt}\ {\isacharunderscore}{\kern0pt}{\isachardot}{\kern0pt}\ {\isacharbrackleft}{\kern0pt}{\isacharbrackright}{\kern0pt}{\isacharparenright}{\kern0pt}{\isacharparenright}{\kern0pt}\ \isavar{{\isasymGamma}}\ {\isacharparenleft}{\kern0pt}\isaconst{bsub}\ {\isacharparenleft}{\kern0pt}\isaconst{sit{\isacharunderscore}{\kern0pt}trt}\ \isavar{t}{\isacharparenright}{\kern0pt}\ {\isacharparenleft}{\kern0pt}\isaconst{sit{\isacharunderscore}{\kern0pt}tr}\ \isavar{Ws}\ \isavar{A}{\isacharparenright}{\kern0pt}{\isacharparenright}{\kern0pt}\ {\isacharequal}{\kern0pt}\ \isaconst{prf{\isacharunderscore}{\kern0pt}derives{\isachardot}{\kern0pt}entails}\ {\isacharparenleft}{\kern0pt}\isaconst{sri{\isacharunderscore}{\kern0pt}host{\isachardot}{\kern0pt}sri{\isacharunderscore}{\kern0pt}derives}\ \isaconst{rku{\isacharunderscore}{\kern0pt}E}\ \isaconst{rku{\isacharunderscore}{\kern0pt}ar}\ \isaconst{rku{\isacharunderscore}{\kern0pt}ante}\ {\isacharparenleft}{\kern0pt}\isaconst{sri{\isacharunderscore}{\kern0pt}tab{\isachardot}{\kern0pt}sgf{\isacharunderscore}{\kern0pt}gfix}\ \isaconst{rku{\isacharunderscore}{\kern0pt}E}\ \isaconst{rku{\isacharunderscore}{\kern0pt}ar}{\isacharparenright}{\kern0pt}\ {\isacharparenleft}{\kern0pt}{\isasymlambda}{\isacharunderscore}{\kern0pt}\ {\isacharunderscore}{\kern0pt}{\isachardot}{\kern0pt}\ {\isacharbrackleft}{\kern0pt}{\isacharbrackright}{\kern0pt}{\isacharparenright}{\kern0pt}{\isacharparenright}{\kern0pt}\ \isavar{{\isasymGamma}}\ {\isacharparenleft}{\kern0pt}\isaconst{sit{\isacharunderscore}{\kern0pt}tr}\ \isavar{Ws}\ {\isacharparenleft}{\kern0pt}\isaconst{sit{\isacharunderscore}{\kern0pt}sub}\ {\isacharparenleft}{\kern0pt}\isaconst{sit{\isacharunderscore}{\kern0pt}s{\isadigit{0}}}\ \isavar{t}{\isacharparenright}{\kern0pt}\ \isavar{A}{\isacharparenright}{\kern0pt}{\isacharparenright}{\kern0pt}}%
}%
\SNIP{SIGA-Paper-Statements:thm:sit-tr-sg-0}{%
\isakeywordONE{thm}\isamarkupfalse%
\ sit{\isacharunderscore}{\kern0pt}tr{\isacharunderscore}{\kern0pt}sg%
\isanewline%
}%
\SNIP{SIGA-Paper-Statements:thm:sit-tr-sg-1}{%
\isa{{\isasymlbrakk}\isaconst{sit{\isacharunderscore}{\kern0pt}Wok}\ \isavar{Ws}{\isacharsemicolon}{\kern0pt}\ \isaconst{wfcW}\ {\isacharparenleft}{\kern0pt}\isaconst{wftx}\ \isaconst{rku{\isacharunderscore}{\kern0pt}E}{\isacharparenright}{\kern0pt}\ \isavar{{\isasymGamma}}{\isacharsemicolon}{\kern0pt}\ \isaconst{prf{\isacharunderscore}{\kern0pt}derives{\isachardot}{\kern0pt}entails}\ {\isacharparenleft}{\kern0pt}\isaconst{sri{\isacharunderscore}{\kern0pt}host{\isachardot}{\kern0pt}sri{\isacharunderscore}{\kern0pt}derives}\ \isaconst{rku{\isacharunderscore}{\kern0pt}E}\ \isaconst{rku{\isacharunderscore}{\kern0pt}ar}\ \isaconst{rku{\isacharunderscore}{\kern0pt}ante}\ {\isacharparenleft}{\kern0pt}\isaconst{sri{\isacharunderscore}{\kern0pt}tab{\isachardot}{\kern0pt}sgf{\isacharunderscore}{\kern0pt}gfix}\ \isaconst{rku{\isacharunderscore}{\kern0pt}E}\ \isaconst{rku{\isacharunderscore}{\kern0pt}ar}{\isacharparenright}{\kern0pt}\ {\isacharparenleft}{\kern0pt}{\isasymlambda}{\isacharunderscore}{\kern0pt}\ {\isacharunderscore}{\kern0pt}{\isachardot}{\kern0pt}\ {\isacharbrackleft}{\kern0pt}{\isacharbrackright}{\kern0pt}{\isacharparenright}{\kern0pt}{\isacharparenright}{\kern0pt}\ \isavar{{\isasymGamma}}\ {\isacharparenleft}{\kern0pt}\isaconst{sit{\isacharunderscore}{\kern0pt}trt}\ \isavar{s}\ \isactrlbold N{\isacharparenright}{\kern0pt}{\isacharsemicolon}{\kern0pt}\ {\isasymforall}\isabound{v}{\isasymin}\isaconst{set}\ {\isacharparenleft}{\kern0pt}\isaconst{sit{\isacharunderscore}{\kern0pt}fvs}\ \isavar{A}{\isacharparenright}{\kern0pt}{\isachardot}{\kern0pt}\ \isabound{v}\ {\isasymnoteq}\ \isavar{x}\ {\isasymlongrightarrow}\ \isaconst{prf{\isacharunderscore}{\kern0pt}derives{\isachardot}{\kern0pt}entails}\ {\isacharparenleft}{\kern0pt}\isaconst{sri{\isacharunderscore}{\kern0pt}host{\isachardot}{\kern0pt}sri{\isacharunderscore}{\kern0pt}derives}\ \isaconst{rku{\isacharunderscore}{\kern0pt}E}\ \isaconst{rku{\isacharunderscore}{\kern0pt}ar}\ \isaconst{rku{\isacharunderscore}{\kern0pt}ante}\ {\isacharparenleft}{\kern0pt}\isaconst{sri{\isacharunderscore}{\kern0pt}tab{\isachardot}{\kern0pt}sgf{\isacharunderscore}{\kern0pt}gfix}\ \isaconst{rku{\isacharunderscore}{\kern0pt}E}\ \isaconst{rku{\isacharunderscore}{\kern0pt}ar}{\isacharparenright}{\kern0pt}\ {\isacharparenleft}{\kern0pt}{\isasymlambda}{\isacharunderscore}{\kern0pt}\ {\isacharunderscore}{\kern0pt}{\isachardot}{\kern0pt}\ {\isacharbrackleft}{\kern0pt}{\isacharbrackright}{\kern0pt}{\isacharparenright}{\kern0pt}{\isacharparenright}{\kern0pt}\ \isavar{{\isasymGamma}}\ {\isacharparenleft}{\kern0pt}\isaconst{trmVar}\ \isabound{v}\ \isactrlbold N{\isacharparenright}{\kern0pt}{\isacharsemicolon}{\kern0pt}\ {\isasymforall}\isabound{v}{\isasymin}\isaconst{set}\ {\isacharparenleft}{\kern0pt}\isaconst{sit{\isacharunderscore}{\kern0pt}fvs}\ {\isacharparenleft}{\kern0pt}\isaconst{sit{\isacharunderscore}{\kern0pt}sub}\ {\isacharparenleft}{\kern0pt}\isaconst{sit{\isacharunderscore}{\kern0pt}sg}\ \isavar{x}\ \isavar{s}{\isacharparenright}{\kern0pt}\ \isavar{A}{\isacharparenright}{\kern0pt}{\isacharparenright}{\kern0pt}{\isachardot}{\kern0pt}\ \isaconst{prf{\isacharunderscore}{\kern0pt}derives{\isachardot}{\kern0pt}entails}\ {\isacharparenleft}{\kern0pt}\isaconst{sri{\isacharunderscore}{\kern0pt}host{\isachardot}{\kern0pt}sri{\isacharunderscore}{\kern0pt}derives}\ \isaconst{rku{\isacharunderscore}{\kern0pt}E}\ \isaconst{rku{\isacharunderscore}{\kern0pt}ar}\ \isaconst{rku{\isacharunderscore}{\kern0pt}ante}\ {\isacharparenleft}{\kern0pt}\isaconst{sri{\isacharunderscore}{\kern0pt}tab{\isachardot}{\kern0pt}sgf{\isacharunderscore}{\kern0pt}gfix}\ \isaconst{rku{\isacharunderscore}{\kern0pt}E}\ \isaconst{rku{\isacharunderscore}{\kern0pt}ar}{\isacharparenright}{\kern0pt}\ {\isacharparenleft}{\kern0pt}{\isasymlambda}{\isacharunderscore}{\kern0pt}\ {\isacharunderscore}{\kern0pt}{\isachardot}{\kern0pt}\ {\isacharbrackleft}{\kern0pt}{\isacharbrackright}{\kern0pt}{\isacharparenright}{\kern0pt}{\isacharparenright}{\kern0pt}\ \isavar{{\isasymGamma}}\ {\isacharparenleft}{\kern0pt}\isaconst{trmVar}\ \isabound{v}\ \isactrlbold N{\isacharparenright}{\kern0pt}{\isasymrbrakk}\ {\isasymLongrightarrow}\ \isaconst{prf{\isacharunderscore}{\kern0pt}derives{\isachardot}{\kern0pt}entails}\ {\isacharparenleft}{\kern0pt}\isaconst{sri{\isacharunderscore}{\kern0pt}host{\isachardot}{\kern0pt}sri{\isacharunderscore}{\kern0pt}derives}\ \isaconst{rku{\isacharunderscore}{\kern0pt}E}\ \isaconst{rku{\isacharunderscore}{\kern0pt}ar}\ \isaconst{rku{\isacharunderscore}{\kern0pt}ante}\ {\isacharparenleft}{\kern0pt}\isaconst{sri{\isacharunderscore}{\kern0pt}tab{\isachardot}{\kern0pt}sgf{\isacharunderscore}{\kern0pt}gfix}\ \isaconst{rku{\isacharunderscore}{\kern0pt}E}\ \isaconst{rku{\isacharunderscore}{\kern0pt}ar}{\isacharparenright}{\kern0pt}\ {\isacharparenleft}{\kern0pt}{\isasymlambda}{\isacharunderscore}{\kern0pt}\ {\isacharunderscore}{\kern0pt}{\isachardot}{\kern0pt}\ {\isacharbrackleft}{\kern0pt}{\isacharbrackright}{\kern0pt}{\isacharparenright}{\kern0pt}{\isacharparenright}{\kern0pt}\ \isavar{{\isasymGamma}}\ {\isacharparenleft}{\kern0pt}{\isacharbrackleft}{\kern0pt}\isavar{x}{\isasymZpinj}\isaconst{sit{\isacharunderscore}{\kern0pt}trt}\ \isavar{s}{\isacharbrackright}{\kern0pt}\isaconst{sit{\isacharunderscore}{\kern0pt}tr}\ \isavar{Ws}\ \isavar{A}{\isacharparenright}{\kern0pt}\ {\isacharequal}{\kern0pt}\ \isaconst{prf{\isacharunderscore}{\kern0pt}derives{\isachardot}{\kern0pt}entails}\ {\isacharparenleft}{\kern0pt}\isaconst{sri{\isacharunderscore}{\kern0pt}host{\isachardot}{\kern0pt}sri{\isacharunderscore}{\kern0pt}derives}\ \isaconst{rku{\isacharunderscore}{\kern0pt}E}\ \isaconst{rku{\isacharunderscore}{\kern0pt}ar}\ \isaconst{rku{\isacharunderscore}{\kern0pt}ante}\ {\isacharparenleft}{\kern0pt}\isaconst{sri{\isacharunderscore}{\kern0pt}tab{\isachardot}{\kern0pt}sgf{\isacharunderscore}{\kern0pt}gfix}\ \isaconst{rku{\isacharunderscore}{\kern0pt}E}\ \isaconst{rku{\isacharunderscore}{\kern0pt}ar}{\isacharparenright}{\kern0pt}\ {\isacharparenleft}{\kern0pt}{\isasymlambda}{\isacharunderscore}{\kern0pt}\ {\isacharunderscore}{\kern0pt}{\isachardot}{\kern0pt}\ {\isacharbrackleft}{\kern0pt}{\isacharbrackright}{\kern0pt}{\isacharparenright}{\kern0pt}{\isacharparenright}{\kern0pt}\ \isavar{{\isasymGamma}}\ {\isacharparenleft}{\kern0pt}\isaconst{sit{\isacharunderscore}{\kern0pt}tr}\ \isavar{Ws}\ {\isacharparenleft}{\kern0pt}\isaconst{sit{\isacharunderscore}{\kern0pt}sub}\ {\isacharparenleft}{\kern0pt}\isaconst{sit{\isacharunderscore}{\kern0pt}sg}\ \isavar{x}\ \isavar{s}{\isacharparenright}{\kern0pt}\ \isavar{A}{\isacharparenright}{\kern0pt}{\isacharparenright}{\kern0pt}}%
}%
\SNIP{SIGA-Paper-Statements:thm:sit-clo-ax-0}{%
\isakeywordONE{thm}\isamarkupfalse%
\ sit{\isacharunderscore}{\kern0pt}clo{\isacharunderscore}{\kern0pt}ax%
\isanewline%
}%
\SNIP{SIGA-Paper-Statements:thm:sit-clo-ax-1}{%
\isa{{\isasymlbrakk}\isaconst{sit{\isacharunderscore}{\kern0pt}spec{\isacharunderscore}{\kern0pt}ok}\ \isavar{S}{\isacharsemicolon}{\kern0pt}\ \isavar{i}\ {\isacharless}{\kern0pt}\ \isaconst{length}\ \isavar{S}{\isasymrbrakk}\ {\isasymLongrightarrow}\ \isaconst{prf{\isacharunderscore}{\kern0pt}derives{\isachardot}{\kern0pt}entails}\ {\isacharparenleft}{\kern0pt}\isaconst{sri{\isacharunderscore}{\kern0pt}host{\isachardot}{\kern0pt}sri{\isacharunderscore}{\kern0pt}derives}\ \isaconst{rku{\isacharunderscore}{\kern0pt}E}\ \isaconst{rku{\isacharunderscore}{\kern0pt}ar}\ \isaconst{rku{\isacharunderscore}{\kern0pt}ante}\ {\isacharparenleft}{\kern0pt}\isaconst{sri{\isacharunderscore}{\kern0pt}tab{\isachardot}{\kern0pt}sgf{\isacharunderscore}{\kern0pt}gfix}\ \isaconst{rku{\isacharunderscore}{\kern0pt}E}\ \isaconst{rku{\isacharunderscore}{\kern0pt}ar}{\isacharparenright}{\kern0pt}\ {\isacharparenleft}{\kern0pt}{\isasymlambda}{\isacharunderscore}{\kern0pt}\ {\isacharunderscore}{\kern0pt}{\isachardot}{\kern0pt}\ {\isacharbrackleft}{\kern0pt}{\isacharbrackright}{\kern0pt}{\isacharparenright}{\kern0pt}{\isacharparenright}{\kern0pt}\ \isavar{{\isasymGamma}}\ {\isacharparenleft}{\kern0pt}\isaconst{sit{\isacharunderscore}{\kern0pt}tr}\ {\isacharparenleft}{\kern0pt}\isaconst{sit{\isacharunderscore}{\kern0pt}W}\ \isavar{S}{\isacharparenright}{\kern0pt}\ {\isacharparenleft}{\kern0pt}\isaconst{sit{\isacharunderscore}{\kern0pt}CloAx}\ \isavar{i}\ {\isacharparenleft}{\kern0pt}\isaconst{fst}\ {\isacharparenleft}{\kern0pt}\isavar{S}\ {\isacharbang}{\kern0pt}\ \isavar{i}{\isacharparenright}{\kern0pt}{\isacharparenright}{\kern0pt}\ {\isacharparenleft}{\kern0pt}\isaconst{snd}\ {\isacharparenleft}{\kern0pt}\isavar{S}\ {\isacharbang}{\kern0pt}\ \isavar{i}{\isacharparenright}{\kern0pt}{\isacharparenright}{\kern0pt}{\isacharparenright}{\kern0pt}{\isacharparenright}{\kern0pt}}%
}%
\SNIP{SIGA-Paper-Statements:thm:sit-clo-rule-0}{%
\isakeywordONE{thm}\isamarkupfalse%
\ sit{\isacharunderscore}{\kern0pt}clo{\isacharunderscore}{\kern0pt}rule%
\isanewline%
}%
\SNIP{SIGA-Paper-Statements:thm:sit-clo-rule-1}{%
\isa{{\isasymlbrakk}\isaconst{sit{\isacharunderscore}{\kern0pt}spec{\isacharunderscore}{\kern0pt}ok}\ \isavar{S}{\isacharsemicolon}{\kern0pt}\ \isavar{i}\ {\isacharless}{\kern0pt}\ \isaconst{length}\ \isavar{S}{\isacharsemicolon}{\kern0pt}\ \isaconst{wftx}\ \isaconst{rku{\isacharunderscore}{\kern0pt}E}\ \isavar{x}{\isacharsemicolon}{\kern0pt}\ \isaconst{prf{\isacharunderscore}{\kern0pt}derives{\isachardot}{\kern0pt}entails}\ {\isacharparenleft}{\kern0pt}\isaconst{sri{\isacharunderscore}{\kern0pt}host{\isachardot}{\kern0pt}sri{\isacharunderscore}{\kern0pt}derives}\ \isaconst{rku{\isacharunderscore}{\kern0pt}E}\ \isaconst{rku{\isacharunderscore}{\kern0pt}ar}\ \isaconst{rku{\isacharunderscore}{\kern0pt}ante}\ {\isacharparenleft}{\kern0pt}\isaconst{sri{\isacharunderscore}{\kern0pt}tab{\isachardot}{\kern0pt}sgf{\isacharunderscore}{\kern0pt}gfix}\ \isaconst{rku{\isacharunderscore}{\kern0pt}E}\ \isaconst{rku{\isacharunderscore}{\kern0pt}ar}{\isacharparenright}{\kern0pt}\ {\isacharparenleft}{\kern0pt}{\isasymlambda}{\isacharunderscore}{\kern0pt}\ {\isacharunderscore}{\kern0pt}{\isachardot}{\kern0pt}\ {\isacharbrackleft}{\kern0pt}{\isacharbrackright}{\kern0pt}{\isacharparenright}{\kern0pt}{\isacharparenright}{\kern0pt}\ \isavar{{\isasymGamma}}\ {\isacharparenleft}{\kern0pt}\isaconst{sit{\isacharunderscore}{\kern0pt}Bd}\ {\isacharparenleft}{\kern0pt}\isaconst{sit{\isacharunderscore}{\kern0pt}W}\ \isavar{S}{\isacharparenright}{\kern0pt}\ {\isacharparenleft}{\kern0pt}\isaconst{fst}\ {\isacharparenleft}{\kern0pt}\isavar{S}\ {\isacharbang}{\kern0pt}\ \isavar{i}{\isacharparenright}{\kern0pt}{\isacharparenright}{\kern0pt}\ {\isacharparenleft}{\kern0pt}\isaconst{snd}\ {\isacharparenleft}{\kern0pt}\isavar{S}\ {\isacharbang}{\kern0pt}\ \isavar{i}{\isacharparenright}{\kern0pt}{\isacharparenright}{\kern0pt}\ \isavar{x}\ {\isacharparenleft}{\kern0pt}\isaconst{sit{\isacharunderscore}{\kern0pt}W}\ \isavar{S}\ \isavar{i}{\isacharparenright}{\kern0pt}{\isacharparenright}{\kern0pt}{\isasymrbrakk}\ {\isasymLongrightarrow}\ \isaconst{prf{\isacharunderscore}{\kern0pt}derives{\isachardot}{\kern0pt}entails}\ {\isacharparenleft}{\kern0pt}\isaconst{sri{\isacharunderscore}{\kern0pt}host{\isachardot}{\kern0pt}sri{\isacharunderscore}{\kern0pt}derives}\ \isaconst{rku{\isacharunderscore}{\kern0pt}E}\ \isaconst{rku{\isacharunderscore}{\kern0pt}ar}\ \isaconst{rku{\isacharunderscore}{\kern0pt}ante}\ {\isacharparenleft}{\kern0pt}\isaconst{sri{\isacharunderscore}{\kern0pt}tab{\isachardot}{\kern0pt}sgf{\isacharunderscore}{\kern0pt}gfix}\ \isaconst{rku{\isacharunderscore}{\kern0pt}E}\ \isaconst{rku{\isacharunderscore}{\kern0pt}ar}{\isacharparenright}{\kern0pt}\ {\isacharparenleft}{\kern0pt}{\isasymlambda}{\isacharunderscore}{\kern0pt}\ {\isacharunderscore}{\kern0pt}{\isachardot}{\kern0pt}\ {\isacharbrackleft}{\kern0pt}{\isacharbrackright}{\kern0pt}{\isacharparenright}{\kern0pt}{\isacharparenright}{\kern0pt}\ \isavar{{\isasymGamma}}\ {\isacharparenleft}{\kern0pt}\isaconst{sit{\isacharunderscore}{\kern0pt}W}\ \isavar{S}\ \isavar{i}\ \isactrlbold {\isasymcdot}\ \isavar{x}{\isacharparenright}{\kern0pt}}%
}%
\SNIP{SIGA-Paper-Statements:thm:sit-ind-rule-0}{%
\isakeywordONE{thm}\isamarkupfalse%
\ sit{\isacharunderscore}{\kern0pt}ind{\isacharunderscore}{\kern0pt}rule%
\isanewline%
}%
\SNIP{SIGA-Paper-Statements:thm:sit-ind-rule-1}{%
\isa{{\isasymlbrakk}\isaconst{sit{\isacharunderscore}{\kern0pt}spec{\isacharunderscore}{\kern0pt}ok}\ \isavar{S}{\isacharsemicolon}{\kern0pt}\ \isavar{i}\ {\isacharless}{\kern0pt}\ \isaconst{length}\ \isavar{S}{\isacharsemicolon}{\kern0pt}\ \isaconst{wfcW}\ {\isacharparenleft}{\kern0pt}\isaconst{wftx}\ \isaconst{rku{\isacharunderscore}{\kern0pt}E}{\isacharparenright}{\kern0pt}\ \isavar{{\isasymDelta}}{\isacharsemicolon}{\kern0pt}\ \isaconst{prf{\isacharunderscore}{\kern0pt}derives{\isachardot}{\kern0pt}entails}\ {\isacharparenleft}{\kern0pt}\isaconst{sri{\isacharunderscore}{\kern0pt}host{\isachardot}{\kern0pt}sri{\isacharunderscore}{\kern0pt}derives}\ \isaconst{rku{\isacharunderscore}{\kern0pt}E}\ \isaconst{rku{\isacharunderscore}{\kern0pt}ar}\ \isaconst{rku{\isacharunderscore}{\kern0pt}ante}\ {\isacharparenleft}{\kern0pt}\isaconst{sri{\isacharunderscore}{\kern0pt}tab{\isachardot}{\kern0pt}sgf{\isacharunderscore}{\kern0pt}gfix}\ \isaconst{rku{\isacharunderscore}{\kern0pt}E}\ \isaconst{rku{\isacharunderscore}{\kern0pt}ar}{\isacharparenright}{\kern0pt}\ {\isacharparenleft}{\kern0pt}{\isasymlambda}{\isacharunderscore}{\kern0pt}\ {\isacharunderscore}{\kern0pt}{\isachardot}{\kern0pt}\ {\isacharbrackleft}{\kern0pt}{\isacharbrackright}{\kern0pt}{\isacharparenright}{\kern0pt}{\isacharparenright}{\kern0pt}\ \isavar{{\isasymDelta}}\ {\isacharparenleft}{\kern0pt}\isaconst{sit{\isacharunderscore}{\kern0pt}tr}\ {\isacharparenleft}{\kern0pt}\isaconst{sit{\isacharunderscore}{\kern0pt}W}\ \isavar{S}{\isacharparenright}{\kern0pt}\ {\isacharparenleft}{\kern0pt}\isaconst{sit{\isacharunderscore}{\kern0pt}Prog}\ {\isacharparenleft}{\kern0pt}\isaconst{fst}\ {\isacharparenleft}{\kern0pt}\isavar{S}\ {\isacharbang}{\kern0pt}\ \isavar{i}{\isacharparenright}{\kern0pt}{\isacharparenright}{\kern0pt}\ {\isacharparenleft}{\kern0pt}\isaconst{snd}\ {\isacharparenleft}{\kern0pt}\isavar{S}\ {\isacharbang}{\kern0pt}\ \isavar{i}{\isacharparenright}{\kern0pt}{\isacharparenright}{\kern0pt}\ \isavar{F}{\isacharparenright}{\kern0pt}{\isacharparenright}{\kern0pt}{\isacharsemicolon}{\kern0pt}\ \isaconst{prf{\isacharunderscore}{\kern0pt}derives{\isachardot}{\kern0pt}entails}\ {\isacharparenleft}{\kern0pt}\isaconst{sri{\isacharunderscore}{\kern0pt}host{\isachardot}{\kern0pt}sri{\isacharunderscore}{\kern0pt}derives}\ \isaconst{rku{\isacharunderscore}{\kern0pt}E}\ \isaconst{rku{\isacharunderscore}{\kern0pt}ar}\ \isaconst{rku{\isacharunderscore}{\kern0pt}ante}\ {\isacharparenleft}{\kern0pt}\isaconst{sri{\isacharunderscore}{\kern0pt}tab{\isachardot}{\kern0pt}sgf{\isacharunderscore}{\kern0pt}gfix}\ \isaconst{rku{\isacharunderscore}{\kern0pt}E}\ \isaconst{rku{\isacharunderscore}{\kern0pt}ar}{\isacharparenright}{\kern0pt}\ {\isacharparenleft}{\kern0pt}{\isasymlambda}{\isacharunderscore}{\kern0pt}\ {\isacharunderscore}{\kern0pt}{\isachardot}{\kern0pt}\ {\isacharbrackleft}{\kern0pt}{\isacharbrackright}{\kern0pt}{\isacharparenright}{\kern0pt}{\isacharparenright}{\kern0pt}\ \isavar{{\isasymDelta}}\ {\isacharparenleft}{\kern0pt}\isaconst{sit{\isacharunderscore}{\kern0pt}W}\ \isavar{S}\ \isavar{i}\ \isactrlbold {\isasymcdot}\ \isavar{x}{\isacharparenright}{\kern0pt}{\isacharsemicolon}{\kern0pt}\ \isaconst{prf{\isacharunderscore}{\kern0pt}derives{\isachardot}{\kern0pt}entails}\ {\isacharparenleft}{\kern0pt}\isaconst{sri{\isacharunderscore}{\kern0pt}host{\isachardot}{\kern0pt}sri{\isacharunderscore}{\kern0pt}derives}\ \isaconst{rku{\isacharunderscore}{\kern0pt}E}\ \isaconst{rku{\isacharunderscore}{\kern0pt}ar}\ \isaconst{rku{\isacharunderscore}{\kern0pt}ante}\ {\isacharparenleft}{\kern0pt}\isaconst{sri{\isacharunderscore}{\kern0pt}tab{\isachardot}{\kern0pt}sgf{\isacharunderscore}{\kern0pt}gfix}\ \isaconst{rku{\isacharunderscore}{\kern0pt}E}\ \isaconst{rku{\isacharunderscore}{\kern0pt}ar}{\isacharparenright}{\kern0pt}\ {\isacharparenleft}{\kern0pt}{\isasymlambda}{\isacharunderscore}{\kern0pt}\ {\isacharunderscore}{\kern0pt}{\isachardot}{\kern0pt}\ {\isacharbrackleft}{\kern0pt}{\isacharbrackright}{\kern0pt}{\isacharparenright}{\kern0pt}{\isacharparenright}{\kern0pt}\ \isavar{{\isasymDelta}}\ {\isacharparenleft}{\kern0pt}\isavar{x}\ \isactrlbold N{\isacharparenright}{\kern0pt}{\isasymrbrakk}\ {\isasymLongrightarrow}\ \isaconst{prf{\isacharunderscore}{\kern0pt}derives{\isachardot}{\kern0pt}entails}\ {\isacharparenleft}{\kern0pt}\isaconst{sri{\isacharunderscore}{\kern0pt}host{\isachardot}{\kern0pt}sri{\isacharunderscore}{\kern0pt}derives}\ \isaconst{rku{\isacharunderscore}{\kern0pt}E}\ \isaconst{rku{\isacharunderscore}{\kern0pt}ar}\ \isaconst{rku{\isacharunderscore}{\kern0pt}ante}\ {\isacharparenleft}{\kern0pt}\isaconst{sri{\isacharunderscore}{\kern0pt}tab{\isachardot}{\kern0pt}sgf{\isacharunderscore}{\kern0pt}gfix}\ \isaconst{rku{\isacharunderscore}{\kern0pt}E}\ \isaconst{rku{\isacharunderscore}{\kern0pt}ar}{\isacharparenright}{\kern0pt}\ {\isacharparenleft}{\kern0pt}{\isasymlambda}{\isacharunderscore}{\kern0pt}\ {\isacharunderscore}{\kern0pt}{\isachardot}{\kern0pt}\ {\isacharbrackleft}{\kern0pt}{\isacharbrackright}{\kern0pt}{\isacharparenright}{\kern0pt}{\isacharparenright}{\kern0pt}\ \isavar{{\isasymDelta}}\ {\isacharparenleft}{\kern0pt}\isaconst{bsub}\ \isavar{x}\ {\isacharparenleft}{\kern0pt}\isaconst{sit{\isacharunderscore}{\kern0pt}tr}\ {\isacharparenleft}{\kern0pt}\isaconst{sit{\isacharunderscore}{\kern0pt}W}\ \isavar{S}{\isacharparenright}{\kern0pt}\ \isavar{F}{\isacharparenright}{\kern0pt}{\isacharparenright}{\kern0pt}}%
}%
\SNIP{SIGA-Paper-Statements:thm:sit-step-0}{%
\isakeywordONE{thm}\isamarkupfalse%
\ sit{\isacharunderscore}{\kern0pt}step%
\isanewline%
}%
\SNIP{SIGA-Paper-Statements:thm:sit-step-1}{%
\isa{{\isasymlbrakk}\isaconst{sit{\isacharunderscore}{\kern0pt}Wok}\ \isavar{Ws}{\isacharsemicolon}{\kern0pt}\ \isaconst{set}\ {\isacharparenleft}{\kern0pt}\isaconst{sit{\isacharunderscore}{\kern0pt}fvs}\ \isavar{A}{\isacharparenright}{\kern0pt}\ {\isasymsubseteq}\ {\isacharbraceleft}{\kern0pt}{\isadigit{0}}{\isacharbraceright}{\kern0pt}{\isacharsemicolon}{\kern0pt}\ \isaconst{set}\ {\isacharparenleft}{\kern0pt}\isaconst{sit{\isacharunderscore}{\kern0pt}fvs}\ \isavar{R}{\isacharparenright}{\kern0pt}\ {\isasymsubseteq}\ {\isacharbraceleft}{\kern0pt}{\isadigit{0}}{\isacharcomma}{\kern0pt}\ {\isadigit{1}}{\isacharbraceright}{\kern0pt}{\isacharsemicolon}{\kern0pt}\ \isaconst{wfcW}\ {\isacharparenleft}{\kern0pt}\isaconst{wftx}\ \isaconst{rku{\isacharunderscore}{\kern0pt}E}{\isacharparenright}{\kern0pt}\ \isavar{{\isasymDelta}}{\isacharsemicolon}{\kern0pt}\ \isaconst{prf{\isacharunderscore}{\kern0pt}derives{\isachardot}{\kern0pt}entails}\ {\isacharparenleft}{\kern0pt}\isaconst{sri{\isacharunderscore}{\kern0pt}host{\isachardot}{\kern0pt}sri{\isacharunderscore}{\kern0pt}derives}\ \isaconst{rku{\isacharunderscore}{\kern0pt}E}\ \isaconst{rku{\isacharunderscore}{\kern0pt}ar}\ \isaconst{rku{\isacharunderscore}{\kern0pt}ante}\ {\isacharparenleft}{\kern0pt}\isaconst{sri{\isacharunderscore}{\kern0pt}tab{\isachardot}{\kern0pt}sgf{\isacharunderscore}{\kern0pt}gfix}\ \isaconst{rku{\isacharunderscore}{\kern0pt}E}\ \isaconst{rku{\isacharunderscore}{\kern0pt}ar}{\isacharparenright}{\kern0pt}\ {\isacharparenleft}{\kern0pt}{\isasymlambda}{\isacharunderscore}{\kern0pt}\ {\isacharunderscore}{\kern0pt}{\isachardot}{\kern0pt}\ {\isacharbrackleft}{\kern0pt}{\isacharbrackright}{\kern0pt}{\isacharparenright}{\kern0pt}{\isacharparenright}{\kern0pt}\ \isavar{{\isasymDelta}}\ {\isacharparenleft}{\kern0pt}\isaconst{sit{\isacharunderscore}{\kern0pt}tr}\ \isavar{Ws}\ {\isacharparenleft}{\kern0pt}\isaconst{sit{\isacharunderscore}{\kern0pt}Prog}\ \isavar{A}\ \isavar{R}\ \isavar{F}{\isacharparenright}{\kern0pt}{\isacharparenright}{\kern0pt}{\isacharsemicolon}{\kern0pt}\ \isaconst{prf{\isacharunderscore}{\kern0pt}derives{\isachardot}{\kern0pt}entails}\ {\isacharparenleft}{\kern0pt}\isaconst{sri{\isacharunderscore}{\kern0pt}host{\isachardot}{\kern0pt}sri{\isacharunderscore}{\kern0pt}derives}\ \isaconst{rku{\isacharunderscore}{\kern0pt}E}\ \isaconst{rku{\isacharunderscore}{\kern0pt}ar}\ \isaconst{rku{\isacharunderscore}{\kern0pt}ante}\ {\isacharparenleft}{\kern0pt}\isaconst{sri{\isacharunderscore}{\kern0pt}tab{\isachardot}{\kern0pt}sgf{\isacharunderscore}{\kern0pt}gfix}\ \isaconst{rku{\isacharunderscore}{\kern0pt}E}\ \isaconst{rku{\isacharunderscore}{\kern0pt}ar}{\isacharparenright}{\kern0pt}\ {\isacharparenleft}{\kern0pt}{\isasymlambda}{\isacharunderscore}{\kern0pt}\ {\isacharunderscore}{\kern0pt}{\isachardot}{\kern0pt}\ {\isacharbrackleft}{\kern0pt}{\isacharbrackright}{\kern0pt}{\isacharparenright}{\kern0pt}{\isacharparenright}{\kern0pt}\ \isavar{{\isasymDelta}}\ {\isacharparenleft}{\kern0pt}\isavar{x}\ \isactrlbold N{\isacharparenright}{\kern0pt}{\isacharsemicolon}{\kern0pt}\ \isaconst{prf{\isacharunderscore}{\kern0pt}derives{\isachardot}{\kern0pt}entails}\ {\isacharparenleft}{\kern0pt}\isaconst{sri{\isacharunderscore}{\kern0pt}host{\isachardot}{\kern0pt}sri{\isacharunderscore}{\kern0pt}derives}\ \isaconst{rku{\isacharunderscore}{\kern0pt}E}\ \isaconst{rku{\isacharunderscore}{\kern0pt}ar}\ \isaconst{rku{\isacharunderscore}{\kern0pt}ante}\ {\isacharparenleft}{\kern0pt}\isaconst{sri{\isacharunderscore}{\kern0pt}tab{\isachardot}{\kern0pt}sgf{\isacharunderscore}{\kern0pt}gfix}\ \isaconst{rku{\isacharunderscore}{\kern0pt}E}\ \isaconst{rku{\isacharunderscore}{\kern0pt}ar}{\isacharparenright}{\kern0pt}\ {\isacharparenleft}{\kern0pt}{\isasymlambda}{\isacharunderscore}{\kern0pt}\ {\isacharunderscore}{\kern0pt}{\isachardot}{\kern0pt}\ {\isacharbrackleft}{\kern0pt}{\isacharbrackright}{\kern0pt}{\isacharparenright}{\kern0pt}{\isacharparenright}{\kern0pt}\ \isavar{{\isasymDelta}}\ {\isacharparenleft}{\kern0pt}\isaconst{sit{\isacharunderscore}{\kern0pt}Bd}\ \isavar{Ws}\ \isavar{A}\ \isavar{R}\ \isavar{x}\ {\isacharparenleft}{\kern0pt}\isactrlbold {\isasymlambda}\isaconst{sit{\isacharunderscore}{\kern0pt}tr}\ \isavar{Ws}\ \isavar{F}{\isacharparenright}{\kern0pt}{\isacharparenright}{\kern0pt}{\isasymrbrakk}\ {\isasymLongrightarrow}\ \isaconst{prf{\isacharunderscore}{\kern0pt}derives{\isachardot}{\kern0pt}entails}\ {\isacharparenleft}{\kern0pt}\isaconst{sri{\isacharunderscore}{\kern0pt}host{\isachardot}{\kern0pt}sri{\isacharunderscore}{\kern0pt}derives}\ \isaconst{rku{\isacharunderscore}{\kern0pt}E}\ \isaconst{rku{\isacharunderscore}{\kern0pt}ar}\ \isaconst{rku{\isacharunderscore}{\kern0pt}ante}\ {\isacharparenleft}{\kern0pt}\isaconst{sri{\isacharunderscore}{\kern0pt}tab{\isachardot}{\kern0pt}sgf{\isacharunderscore}{\kern0pt}gfix}\ \isaconst{rku{\isacharunderscore}{\kern0pt}E}\ \isaconst{rku{\isacharunderscore}{\kern0pt}ar}{\isacharparenright}{\kern0pt}\ {\isacharparenleft}{\kern0pt}{\isasymlambda}{\isacharunderscore}{\kern0pt}\ {\isacharunderscore}{\kern0pt}{\isachardot}{\kern0pt}\ {\isacharbrackleft}{\kern0pt}{\isacharbrackright}{\kern0pt}{\isacharparenright}{\kern0pt}{\isacharparenright}{\kern0pt}\ \isavar{{\isasymDelta}}\ {\isacharparenleft}{\kern0pt}\isaconst{bsub}\ \isavar{x}\ {\isacharparenleft}{\kern0pt}\isaconst{sit{\isacharunderscore}{\kern0pt}tr}\ \isavar{Ws}\ \isavar{F}{\isacharparenright}{\kern0pt}{\isacharparenright}{\kern0pt}}%
}%
\SNIP{SIGA-Paper-Statements:thm:sit-interp-gen-0}{%
\isakeywordONE{thm}\isamarkupfalse%
\ sit{\isacharunderscore}{\kern0pt}interp{\isacharunderscore}{\kern0pt}gen%
\isanewline%
}%
\SNIP{SIGA-Paper-Statements:thm:sit-interp-gen-1}{%
\isa{{\isasymlbrakk}\isaconst{sit{\isacharunderscore}{\kern0pt}spec{\isacharunderscore}{\kern0pt}ok}\ \isavar{S}{\isacharsemicolon}{\kern0pt}\ \isaconst{sit{\isacharunderscore}{\kern0pt}derives}\ \isavar{S}\ \isavar{D}\ \isavar{G}\ \isavar{C}{\isacharsemicolon}{\kern0pt}\ {\isasymforall}\isabound{A}{\isachardot}{\kern0pt}\ \isabound{A}\ {\isacharbar}{\kern0pt}{\isasymin}{\isacharbar}{\kern0pt}\ \isavar{G}\ {\isasymlongrightarrow}\ \isaconst{sit{\isacharunderscore}{\kern0pt}ok}\ \isavar{S}\ \isavar{D}\ \isabound{A}{\isasymrbrakk}\ {\isasymLongrightarrow}\ \isaconst{prf{\isacharunderscore}{\kern0pt}derives{\isachardot}{\kern0pt}entails}\ {\isacharparenleft}{\kern0pt}\isaconst{sri{\isacharunderscore}{\kern0pt}host{\isachardot}{\kern0pt}sri{\isacharunderscore}{\kern0pt}derives}\ \isaconst{rku{\isacharunderscore}{\kern0pt}E}\ \isaconst{rku{\isacharunderscore}{\kern0pt}ar}\ \isaconst{rku{\isacharunderscore}{\kern0pt}ante}\ {\isacharparenleft}{\kern0pt}\isaconst{sri{\isacharunderscore}{\kern0pt}tab{\isachardot}{\kern0pt}sgf{\isacharunderscore}{\kern0pt}gfix}\ \isaconst{rku{\isacharunderscore}{\kern0pt}E}\ \isaconst{rku{\isacharunderscore}{\kern0pt}ar}{\isacharparenright}{\kern0pt}\ {\isacharparenleft}{\kern0pt}{\isasymlambda}{\isacharunderscore}{\kern0pt}\ {\isacharunderscore}{\kern0pt}{\isachardot}{\kern0pt}\ {\isacharbrackleft}{\kern0pt}{\isacharbrackright}{\kern0pt}{\isacharparenright}{\kern0pt}{\isacharparenright}{\kern0pt}\ {\isacharparenleft}{\kern0pt}\isaconst{sit{\isacharunderscore}{\kern0pt}ctx}\ {\isacharparenleft}{\kern0pt}\isaconst{sit{\isacharunderscore}{\kern0pt}W}\ \isavar{S}{\isacharparenright}{\kern0pt}\ \isavar{D}\ \isavar{G}{\isacharparenright}{\kern0pt}\ {\isacharparenleft}{\kern0pt}\isaconst{sit{\isacharunderscore}{\kern0pt}tr}\ {\isacharparenleft}{\kern0pt}\isaconst{sit{\isacharunderscore}{\kern0pt}W}\ \isavar{S}{\isacharparenright}{\kern0pt}\ \isavar{C}{\isacharparenright}{\kern0pt}}%
}%
\SNIP{SIGA-Paper-Statements:thm:sit-tr-impI-0}{%
\isakeywordONE{thm}\isamarkupfalse%
\ sit{\isacharunderscore}{\kern0pt}tr{\isacharunderscore}{\kern0pt}impI%
\isanewline%
}%
\SNIP{SIGA-Paper-Statements:thm:sit-tr-impI-1}{%
\isa{{\isasymlbrakk}\isaconst{sit{\isacharunderscore}{\kern0pt}Wok}\ \isavar{Ws}{\isacharsemicolon}{\kern0pt}\ {\isasymforall}\isabound{v}{\isasymin}\isaconst{set}\ {\isacharparenleft}{\kern0pt}\isaconst{sit{\isacharunderscore}{\kern0pt}fvs}\ \isavar{A}{\isacharparenright}{\kern0pt}{\isachardot}{\kern0pt}\ \isaconst{prf{\isacharunderscore}{\kern0pt}derives{\isachardot}{\kern0pt}entails}\ {\isacharparenleft}{\kern0pt}\isaconst{sri{\isacharunderscore}{\kern0pt}host{\isachardot}{\kern0pt}sri{\isacharunderscore}{\kern0pt}derives}\ \isaconst{rku{\isacharunderscore}{\kern0pt}E}\ \isaconst{rku{\isacharunderscore}{\kern0pt}ar}\ \isaconst{rku{\isacharunderscore}{\kern0pt}ante}\ {\isacharparenleft}{\kern0pt}\isaconst{sri{\isacharunderscore}{\kern0pt}tab{\isachardot}{\kern0pt}sgf{\isacharunderscore}{\kern0pt}gfix}\ \isaconst{rku{\isacharunderscore}{\kern0pt}E}\ \isaconst{rku{\isacharunderscore}{\kern0pt}ar}{\isacharparenright}{\kern0pt}\ {\isacharparenleft}{\kern0pt}{\isasymlambda}{\isacharunderscore}{\kern0pt}\ {\isacharunderscore}{\kern0pt}{\isachardot}{\kern0pt}\ {\isacharbrackleft}{\kern0pt}{\isacharbrackright}{\kern0pt}{\isacharparenright}{\kern0pt}{\isacharparenright}{\kern0pt}\ \isavar{{\isasymGamma}}\ {\isacharparenleft}{\kern0pt}\isaconst{trmVar}\ \isabound{v}\ \isactrlbold N{\isacharparenright}{\kern0pt}{\isacharsemicolon}{\kern0pt}\ \isaconst{prf{\isacharunderscore}{\kern0pt}derives{\isachardot}{\kern0pt}entails}\ {\isacharparenleft}{\kern0pt}\isaconst{sri{\isacharunderscore}{\kern0pt}host{\isachardot}{\kern0pt}sri{\isacharunderscore}{\kern0pt}derives}\ \isaconst{rku{\isacharunderscore}{\kern0pt}E}\ \isaconst{rku{\isacharunderscore}{\kern0pt}ar}\ \isaconst{rku{\isacharunderscore}{\kern0pt}ante}\ {\isacharparenleft}{\kern0pt}\isaconst{sri{\isacharunderscore}{\kern0pt}tab{\isachardot}{\kern0pt}sgf{\isacharunderscore}{\kern0pt}gfix}\ \isaconst{rku{\isacharunderscore}{\kern0pt}E}\ \isaconst{rku{\isacharunderscore}{\kern0pt}ar}{\isacharparenright}{\kern0pt}\ {\isacharparenleft}{\kern0pt}{\isasymlambda}{\isacharunderscore}{\kern0pt}\ {\isacharunderscore}{\kern0pt}{\isachardot}{\kern0pt}\ {\isacharbrackleft}{\kern0pt}{\isacharbrackright}{\kern0pt}{\isacharparenright}{\kern0pt}{\isacharparenright}{\kern0pt}\ {\isacharparenleft}{\kern0pt}\isaconst{sit{\isacharunderscore}{\kern0pt}tr}\ \isavar{Ws}\ \isavar{A}\ {\isasymtriangleright}\ \isavar{{\isasymGamma}}{\isacharparenright}{\kern0pt}\ {\isacharparenleft}{\kern0pt}\isaconst{sit{\isacharunderscore}{\kern0pt}tr}\ \isavar{Ws}\ \isavar{B}{\isacharparenright}{\kern0pt}{\isasymrbrakk}\ {\isasymLongrightarrow}\ \isaconst{prf{\isacharunderscore}{\kern0pt}derives{\isachardot}{\kern0pt}entails}\ {\isacharparenleft}{\kern0pt}\isaconst{sri{\isacharunderscore}{\kern0pt}host{\isachardot}{\kern0pt}sri{\isacharunderscore}{\kern0pt}derives}\ \isaconst{rku{\isacharunderscore}{\kern0pt}E}\ \isaconst{rku{\isacharunderscore}{\kern0pt}ar}\ \isaconst{rku{\isacharunderscore}{\kern0pt}ante}\ {\isacharparenleft}{\kern0pt}\isaconst{sri{\isacharunderscore}{\kern0pt}tab{\isachardot}{\kern0pt}sgf{\isacharunderscore}{\kern0pt}gfix}\ \isaconst{rku{\isacharunderscore}{\kern0pt}E}\ \isaconst{rku{\isacharunderscore}{\kern0pt}ar}{\isacharparenright}{\kern0pt}\ {\isacharparenleft}{\kern0pt}{\isasymlambda}{\isacharunderscore}{\kern0pt}\ {\isacharunderscore}{\kern0pt}{\isachardot}{\kern0pt}\ {\isacharbrackleft}{\kern0pt}{\isacharbrackright}{\kern0pt}{\isacharparenright}{\kern0pt}{\isacharparenright}{\kern0pt}\ \isavar{{\isasymGamma}}\ {\isacharparenleft}{\kern0pt}\isaconst{sit{\isacharunderscore}{\kern0pt}tr}\ \isavar{Ws}\ {\isacharparenleft}{\kern0pt}\isaconst{sitImp}\ \isavar{A}\ \isavar{B}{\isacharparenright}{\kern0pt}{\isacharparenright}{\kern0pt}}%
}%
\SNIP{SIGA-Paper-Statements:thm:sit-tr-impE-0}{%
\isakeywordONE{thm}\isamarkupfalse%
\ sit{\isacharunderscore}{\kern0pt}tr{\isacharunderscore}{\kern0pt}impE%
\isanewline%
}%
\SNIP{SIGA-Paper-Statements:thm:sit-tr-impE-1}{%
\isa{{\isasymlbrakk}\isaconst{sit{\isacharunderscore}{\kern0pt}Wok}\ \isavar{Ws}{\isacharsemicolon}{\kern0pt}\ \isaconst{prf{\isacharunderscore}{\kern0pt}derives{\isachardot}{\kern0pt}entails}\ {\isacharparenleft}{\kern0pt}\isaconst{sri{\isacharunderscore}{\kern0pt}host{\isachardot}{\kern0pt}sri{\isacharunderscore}{\kern0pt}derives}\ \isaconst{rku{\isacharunderscore}{\kern0pt}E}\ \isaconst{rku{\isacharunderscore}{\kern0pt}ar}\ \isaconst{rku{\isacharunderscore}{\kern0pt}ante}\ {\isacharparenleft}{\kern0pt}\isaconst{sri{\isacharunderscore}{\kern0pt}tab{\isachardot}{\kern0pt}sgf{\isacharunderscore}{\kern0pt}gfix}\ \isaconst{rku{\isacharunderscore}{\kern0pt}E}\ \isaconst{rku{\isacharunderscore}{\kern0pt}ar}{\isacharparenright}{\kern0pt}\ {\isacharparenleft}{\kern0pt}{\isasymlambda}{\isacharunderscore}{\kern0pt}\ {\isacharunderscore}{\kern0pt}{\isachardot}{\kern0pt}\ {\isacharbrackleft}{\kern0pt}{\isacharbrackright}{\kern0pt}{\isacharparenright}{\kern0pt}{\isacharparenright}{\kern0pt}\ \isavar{{\isasymGamma}}\ {\isacharparenleft}{\kern0pt}\isaconst{sit{\isacharunderscore}{\kern0pt}tr}\ \isavar{Ws}\ {\isacharparenleft}{\kern0pt}\isaconst{sitImp}\ \isavar{A}\ \isavar{B}{\isacharparenright}{\kern0pt}{\isacharparenright}{\kern0pt}{\isacharsemicolon}{\kern0pt}\ \isaconst{prf{\isacharunderscore}{\kern0pt}derives{\isachardot}{\kern0pt}entails}\ {\isacharparenleft}{\kern0pt}\isaconst{sri{\isacharunderscore}{\kern0pt}host{\isachardot}{\kern0pt}sri{\isacharunderscore}{\kern0pt}derives}\ \isaconst{rku{\isacharunderscore}{\kern0pt}E}\ \isaconst{rku{\isacharunderscore}{\kern0pt}ar}\ \isaconst{rku{\isacharunderscore}{\kern0pt}ante}\ {\isacharparenleft}{\kern0pt}\isaconst{sri{\isacharunderscore}{\kern0pt}tab{\isachardot}{\kern0pt}sgf{\isacharunderscore}{\kern0pt}gfix}\ \isaconst{rku{\isacharunderscore}{\kern0pt}E}\ \isaconst{rku{\isacharunderscore}{\kern0pt}ar}{\isacharparenright}{\kern0pt}\ {\isacharparenleft}{\kern0pt}{\isasymlambda}{\isacharunderscore}{\kern0pt}\ {\isacharunderscore}{\kern0pt}{\isachardot}{\kern0pt}\ {\isacharbrackleft}{\kern0pt}{\isacharbrackright}{\kern0pt}{\isacharparenright}{\kern0pt}{\isacharparenright}{\kern0pt}\ \isavar{{\isasymGamma}}\ {\isacharparenleft}{\kern0pt}\isaconst{sit{\isacharunderscore}{\kern0pt}tr}\ \isavar{Ws}\ \isavar{A}{\isacharparenright}{\kern0pt}{\isasymrbrakk}\ {\isasymLongrightarrow}\ \isaconst{prf{\isacharunderscore}{\kern0pt}derives{\isachardot}{\kern0pt}entails}\ {\isacharparenleft}{\kern0pt}\isaconst{sri{\isacharunderscore}{\kern0pt}host{\isachardot}{\kern0pt}sri{\isacharunderscore}{\kern0pt}derives}\ \isaconst{rku{\isacharunderscore}{\kern0pt}E}\ \isaconst{rku{\isacharunderscore}{\kern0pt}ar}\ \isaconst{rku{\isacharunderscore}{\kern0pt}ante}\ {\isacharparenleft}{\kern0pt}\isaconst{sri{\isacharunderscore}{\kern0pt}tab{\isachardot}{\kern0pt}sgf{\isacharunderscore}{\kern0pt}gfix}\ \isaconst{rku{\isacharunderscore}{\kern0pt}E}\ \isaconst{rku{\isacharunderscore}{\kern0pt}ar}{\isacharparenright}{\kern0pt}\ {\isacharparenleft}{\kern0pt}{\isasymlambda}{\isacharunderscore}{\kern0pt}\ {\isacharunderscore}{\kern0pt}{\isachardot}{\kern0pt}\ {\isacharbrackleft}{\kern0pt}{\isacharbrackright}{\kern0pt}{\isacharparenright}{\kern0pt}{\isacharparenright}{\kern0pt}\ \isavar{{\isasymGamma}}\ {\isacharparenleft}{\kern0pt}\isaconst{sit{\isacharunderscore}{\kern0pt}tr}\ \isavar{Ws}\ \isavar{B}{\isacharparenright}{\kern0pt}}%
}%
\SNIP{SIGA-Paper-Statements:thm:sit-ax-eqs-0}{%
\isakeywordONE{thm}\isamarkupfalse%
\ sit{\isacharunderscore}{\kern0pt}ax{\isacharunderscore}{\kern0pt}eqs%
\isanewline%
}%
\SNIP{SIGA-Paper-Statements:thm:sit-ax-eqs-1}{%
\isa{{\isasymlbrakk}\isaconst{sit{\isacharunderscore}{\kern0pt}tvars}\ \isavar{D}\ \isavar{a}{\isacharsemicolon}{\kern0pt}\ \isaconst{sit{\isacharunderscore}{\kern0pt}tvars}\ \isavar{D}\ \isavar{b}{\isasymrbrakk}\ {\isasymLongrightarrow}\ \isaconst{prf{\isacharunderscore}{\kern0pt}derives{\isachardot}{\kern0pt}entails}\ {\isacharparenleft}{\kern0pt}\isaconst{sri{\isacharunderscore}{\kern0pt}host{\isachardot}{\kern0pt}sri{\isacharunderscore}{\kern0pt}derives}\ \isaconst{rku{\isacharunderscore}{\kern0pt}E}\ \isaconst{rku{\isacharunderscore}{\kern0pt}ar}\ \isaconst{rku{\isacharunderscore}{\kern0pt}ante}\ {\isacharparenleft}{\kern0pt}\isaconst{sri{\isacharunderscore}{\kern0pt}tab{\isachardot}{\kern0pt}sgf{\isacharunderscore}{\kern0pt}gfix}\ \isaconst{rku{\isacharunderscore}{\kern0pt}E}\ \isaconst{rku{\isacharunderscore}{\kern0pt}ar}{\isacharparenright}{\kern0pt}\ {\isacharparenleft}{\kern0pt}{\isasymlambda}{\isacharunderscore}{\kern0pt}\ {\isacharunderscore}{\kern0pt}{\isachardot}{\kern0pt}\ {\isacharbrackleft}{\kern0pt}{\isacharbrackright}{\kern0pt}{\isacharparenright}{\kern0pt}{\isacharparenright}{\kern0pt}\ {\isacharparenleft}{\kern0pt}\isaconst{sit{\isacharunderscore}{\kern0pt}ctx}\ \isavar{Ws}\ \isavar{D}\ \isavar{G}{\isacharparenright}{\kern0pt}\ {\isacharparenleft}{\kern0pt}\isaconst{sit{\isacharunderscore}{\kern0pt}tr}\ \isavar{Ws}\ {\isacharparenleft}{\kern0pt}\isaconst{sitEq}\ {\isacharparenleft}{\kern0pt}\isaconst{sitC}\ {\isacharparenleft}{\kern0pt}\isaconst{prInit}\ \isaconst{rInit{\isadigit{0}}}{\isacharparenright}{\kern0pt}\ \isavar{a}\ \isavar{b}{\isacharparenright}{\kern0pt}\ \isaconst{sitZ}{\isacharparenright}{\kern0pt}{\isacharparenright}{\kern0pt}\isasep\isanewline
}%
\SNIP{SIGA-Paper-Statements:thm:sit-ax-eqs-2}{%
{\isasymlbrakk}\isaconst{sit{\isacharunderscore}{\kern0pt}tvars}\ \isavar{D}\ \isavar{a}{\isacharsemicolon}{\kern0pt}\ \isaconst{sit{\isacharunderscore}{\kern0pt}tvars}\ \isavar{D}\ \isavar{b}{\isasymrbrakk}\ {\isasymLongrightarrow}\ \isaconst{prf{\isacharunderscore}{\kern0pt}derives{\isachardot}{\kern0pt}entails}\ {\isacharparenleft}{\kern0pt}\isaconst{sri{\isacharunderscore}{\kern0pt}host{\isachardot}{\kern0pt}sri{\isacharunderscore}{\kern0pt}derives}\ \isaconst{rku{\isacharunderscore}{\kern0pt}E}\ \isaconst{rku{\isacharunderscore}{\kern0pt}ar}\ \isaconst{rku{\isacharunderscore}{\kern0pt}ante}\ {\isacharparenleft}{\kern0pt}\isaconst{sri{\isacharunderscore}{\kern0pt}tab{\isachardot}{\kern0pt}sgf{\isacharunderscore}{\kern0pt}gfix}\ \isaconst{rku{\isacharunderscore}{\kern0pt}E}\ \isaconst{rku{\isacharunderscore}{\kern0pt}ar}{\isacharparenright}{\kern0pt}\ {\isacharparenleft}{\kern0pt}{\isasymlambda}{\isacharunderscore}{\kern0pt}\ {\isacharunderscore}{\kern0pt}{\isachardot}{\kern0pt}\ {\isacharbrackleft}{\kern0pt}{\isacharbrackright}{\kern0pt}{\isacharparenright}{\kern0pt}{\isacharparenright}{\kern0pt}\ {\isacharparenleft}{\kern0pt}\isaconst{sit{\isacharunderscore}{\kern0pt}ctx}\ \isavar{Ws}\ \isavar{D}\ \isavar{G}{\isacharparenright}{\kern0pt}\ {\isacharparenleft}{\kern0pt}\isaconst{sit{\isacharunderscore}{\kern0pt}tr}\ \isavar{Ws}\ {\isacharparenleft}{\kern0pt}\isaconst{sitEq}\ {\isacharparenleft}{\kern0pt}\isaconst{sitC}\ {\isacharparenleft}{\kern0pt}\isaconst{prInit}\ \isaconst{rInitS}{\isacharparenright}{\kern0pt}\ \isavar{a}\ \isavar{b}{\isacharparenright}{\kern0pt}\ {\isacharparenleft}{\kern0pt}\isaconst{sitS}\ \isavar{a}{\isacharparenright}{\kern0pt}{\isacharparenright}{\kern0pt}{\isacharparenright}{\kern0pt}\isasep\isanewline
}%
\SNIP{SIGA-Paper-Statements:thm:sit-ax-eqs-3}{%
{\isasymlbrakk}\isaconst{sit{\isacharunderscore}{\kern0pt}tvars}\ \isavar{D}\ \isavar{a}{\isacharsemicolon}{\kern0pt}\ \isaconst{sit{\isacharunderscore}{\kern0pt}tvars}\ \isavar{D}\ \isavar{b}{\isasymrbrakk}\ {\isasymLongrightarrow}\ \isaconst{prf{\isacharunderscore}{\kern0pt}derives{\isachardot}{\kern0pt}entails}\ {\isacharparenleft}{\kern0pt}\isaconst{sri{\isacharunderscore}{\kern0pt}host{\isachardot}{\kern0pt}sri{\isacharunderscore}{\kern0pt}derives}\ \isaconst{rku{\isacharunderscore}{\kern0pt}E}\ \isaconst{rku{\isacharunderscore}{\kern0pt}ar}\ \isaconst{rku{\isacharunderscore}{\kern0pt}ante}\ {\isacharparenleft}{\kern0pt}\isaconst{sri{\isacharunderscore}{\kern0pt}tab{\isachardot}{\kern0pt}sgf{\isacharunderscore}{\kern0pt}gfix}\ \isaconst{rku{\isacharunderscore}{\kern0pt}E}\ \isaconst{rku{\isacharunderscore}{\kern0pt}ar}{\isacharparenright}{\kern0pt}\ {\isacharparenleft}{\kern0pt}{\isasymlambda}{\isacharunderscore}{\kern0pt}\ {\isacharunderscore}{\kern0pt}{\isachardot}{\kern0pt}\ {\isacharbrackleft}{\kern0pt}{\isacharbrackright}{\kern0pt}{\isacharparenright}{\kern0pt}{\isacharparenright}{\kern0pt}\ {\isacharparenleft}{\kern0pt}\isaconst{sit{\isacharunderscore}{\kern0pt}ctx}\ \isavar{Ws}\ \isavar{D}\ \isavar{G}{\isacharparenright}{\kern0pt}\ {\isacharparenleft}{\kern0pt}\isaconst{sit{\isacharunderscore}{\kern0pt}tr}\ \isavar{Ws}\ {\isacharparenleft}{\kern0pt}\isaconst{sitEq}\ {\isacharparenleft}{\kern0pt}\isaconst{sitC}\ {\isacharparenleft}{\kern0pt}\isaconst{prInit}\ \isaconst{rInitL}{\isacharparenright}{\kern0pt}\ \isavar{a}\ \isavar{b}{\isacharparenright}{\kern0pt}\ \isavar{a}{\isacharparenright}{\kern0pt}{\isacharparenright}{\kern0pt}\isasep\isanewline
}%
\SNIP{SIGA-Paper-Statements:thm:sit-ax-eqs-4}{%
{\isasymlbrakk}\isaconst{sit{\isacharunderscore}{\kern0pt}tvars}\ \isavar{D}\ \isavar{a}{\isacharsemicolon}{\kern0pt}\ \isaconst{sit{\isacharunderscore}{\kern0pt}tvars}\ \isavar{D}\ \isavar{b}{\isasymrbrakk}\ {\isasymLongrightarrow}\ \isaconst{prf{\isacharunderscore}{\kern0pt}derives{\isachardot}{\kern0pt}entails}\ {\isacharparenleft}{\kern0pt}\isaconst{sri{\isacharunderscore}{\kern0pt}host{\isachardot}{\kern0pt}sri{\isacharunderscore}{\kern0pt}derives}\ \isaconst{rku{\isacharunderscore}{\kern0pt}E}\ \isaconst{rku{\isacharunderscore}{\kern0pt}ar}\ \isaconst{rku{\isacharunderscore}{\kern0pt}ante}\ {\isacharparenleft}{\kern0pt}\isaconst{sri{\isacharunderscore}{\kern0pt}tab{\isachardot}{\kern0pt}sgf{\isacharunderscore}{\kern0pt}gfix}\ \isaconst{rku{\isacharunderscore}{\kern0pt}E}\ \isaconst{rku{\isacharunderscore}{\kern0pt}ar}{\isacharparenright}{\kern0pt}\ {\isacharparenleft}{\kern0pt}{\isasymlambda}{\isacharunderscore}{\kern0pt}\ {\isacharunderscore}{\kern0pt}{\isachardot}{\kern0pt}\ {\isacharbrackleft}{\kern0pt}{\isacharbrackright}{\kern0pt}{\isacharparenright}{\kern0pt}{\isacharparenright}{\kern0pt}\ {\isacharparenleft}{\kern0pt}\isaconst{sit{\isacharunderscore}{\kern0pt}ctx}\ \isavar{Ws}\ \isavar{D}\ \isavar{G}{\isacharparenright}{\kern0pt}\ {\isacharparenleft}{\kern0pt}\isaconst{sit{\isacharunderscore}{\kern0pt}tr}\ \isavar{Ws}\ {\isacharparenleft}{\kern0pt}\isaconst{sitEq}\ {\isacharparenleft}{\kern0pt}\isaconst{sitC}\ {\isacharparenleft}{\kern0pt}\isaconst{prInit}\ \isaconst{rInitR}{\isacharparenright}{\kern0pt}\ \isavar{a}\ \isavar{b}{\isacharparenright}{\kern0pt}\ \isavar{b}{\isacharparenright}{\kern0pt}{\isacharparenright}{\kern0pt}\isasep\isanewline
}%
\SNIP{SIGA-Paper-Statements:thm:sit-ax-eqs-5}{%
{\isasymlbrakk}\isaconst{sit{\isacharunderscore}{\kern0pt}tvars}\ \isavar{D}\ \isavar{a}{\isacharsemicolon}{\kern0pt}\ \isaconst{sit{\isacharunderscore}{\kern0pt}tvars}\ \isavar{D}\ \isavar{b}{\isasymrbrakk}\ {\isasymLongrightarrow}\ \isaconst{prf{\isacharunderscore}{\kern0pt}derives{\isachardot}{\kern0pt}entails}\ {\isacharparenleft}{\kern0pt}\isaconst{sri{\isacharunderscore}{\kern0pt}host{\isachardot}{\kern0pt}sri{\isacharunderscore}{\kern0pt}derives}\ \isaconst{rku{\isacharunderscore}{\kern0pt}E}\ \isaconst{rku{\isacharunderscore}{\kern0pt}ar}\ \isaconst{rku{\isacharunderscore}{\kern0pt}ante}\ {\isacharparenleft}{\kern0pt}\isaconst{sri{\isacharunderscore}{\kern0pt}tab{\isachardot}{\kern0pt}sgf{\isacharunderscore}{\kern0pt}gfix}\ \isaconst{rku{\isacharunderscore}{\kern0pt}E}\ \isaconst{rku{\isacharunderscore}{\kern0pt}ar}{\isacharparenright}{\kern0pt}\ {\isacharparenleft}{\kern0pt}{\isasymlambda}{\isacharunderscore}{\kern0pt}\ {\isacharunderscore}{\kern0pt}{\isachardot}{\kern0pt}\ {\isacharbrackleft}{\kern0pt}{\isacharbrackright}{\kern0pt}{\isacharparenright}{\kern0pt}{\isacharparenright}{\kern0pt}\ {\isacharparenleft}{\kern0pt}\isaconst{sit{\isacharunderscore}{\kern0pt}ctx}\ \isavar{Ws}\ \isavar{D}\ \isavar{G}{\isacharparenright}{\kern0pt}\ {\isacharparenleft}{\kern0pt}\isaconst{sit{\isacharunderscore}{\kern0pt}tr}\ \isavar{Ws}\ {\isacharparenleft}{\kern0pt}\isaconst{sitEq}\ {\isacharparenleft}{\kern0pt}\isaconst{sitC}\ {\isacharparenleft}{\kern0pt}\isaconst{prSub}\ \isavar{g}\ \isavar{h{\isadigit{1}}{\isachardot}{\kern0pt}{\isadigit{0}}}\ \isavar{h{\isadigit{2}}{\isachardot}{\kern0pt}{\isadigit{0}}}{\isacharparenright}{\kern0pt}\ \isavar{a}\ \isavar{b}{\isacharparenright}{\kern0pt}\ {\isacharparenleft}{\kern0pt}\isaconst{sitC}\ \isavar{g}\ {\isacharparenleft}{\kern0pt}\isaconst{sitC}\ \isavar{h{\isadigit{1}}{\isachardot}{\kern0pt}{\isadigit{0}}}\ \isavar{a}\ \isavar{b}{\isacharparenright}{\kern0pt}\ {\isacharparenleft}{\kern0pt}\isaconst{sitC}\ \isavar{h{\isadigit{2}}{\isachardot}{\kern0pt}{\isadigit{0}}}\ \isavar{a}\ \isavar{b}{\isacharparenright}{\kern0pt}{\isacharparenright}{\kern0pt}{\isacharparenright}{\kern0pt}{\isacharparenright}{\kern0pt}\isasep\isanewline
}%
\SNIP{SIGA-Paper-Statements:thm:sit-ax-eqs-6}{%
{\isasymlbrakk}\isaconst{sit{\isacharunderscore}{\kern0pt}tvars}\ \isavar{D}\ \isavar{a}{\isacharsemicolon}{\kern0pt}\ \isaconst{sit{\isacharunderscore}{\kern0pt}tvars}\ \isavar{D}\ \isavar{b}{\isasymrbrakk}\ {\isasymLongrightarrow}\ \isaconst{prf{\isacharunderscore}{\kern0pt}derives{\isachardot}{\kern0pt}entails}\ {\isacharparenleft}{\kern0pt}\isaconst{sri{\isacharunderscore}{\kern0pt}host{\isachardot}{\kern0pt}sri{\isacharunderscore}{\kern0pt}derives}\ \isaconst{rku{\isacharunderscore}{\kern0pt}E}\ \isaconst{rku{\isacharunderscore}{\kern0pt}ar}\ \isaconst{rku{\isacharunderscore}{\kern0pt}ante}\ {\isacharparenleft}{\kern0pt}\isaconst{sri{\isacharunderscore}{\kern0pt}tab{\isachardot}{\kern0pt}sgf{\isacharunderscore}{\kern0pt}gfix}\ \isaconst{rku{\isacharunderscore}{\kern0pt}E}\ \isaconst{rku{\isacharunderscore}{\kern0pt}ar}{\isacharparenright}{\kern0pt}\ {\isacharparenleft}{\kern0pt}{\isasymlambda}{\isacharunderscore}{\kern0pt}\ {\isacharunderscore}{\kern0pt}{\isachardot}{\kern0pt}\ {\isacharbrackleft}{\kern0pt}{\isacharbrackright}{\kern0pt}{\isacharparenright}{\kern0pt}{\isacharparenright}{\kern0pt}\ {\isacharparenleft}{\kern0pt}\isaconst{sit{\isacharunderscore}{\kern0pt}ctx}\ \isavar{Ws}\ \isavar{D}\ \isavar{G}{\isacharparenright}{\kern0pt}\ {\isacharparenleft}{\kern0pt}\isaconst{sit{\isacharunderscore}{\kern0pt}tr}\ \isavar{Ws}\ {\isacharparenleft}{\kern0pt}\isaconst{sitEq}\ {\isacharparenleft}{\kern0pt}\isaconst{sitC}\ {\isacharparenleft}{\kern0pt}\isaconst{prRec}\ \isavar{g}\ \isavar{h}\ \isavar{h{\isacharprime}{\kern0pt}}{\isacharparenright}{\kern0pt}\ \isavar{a}\ \isaconst{sitZ}{\isacharparenright}{\kern0pt}\ {\isacharparenleft}{\kern0pt}\isaconst{sitC}\ \isavar{g}\ \isavar{a}\ \isaconst{sitZ}{\isacharparenright}{\kern0pt}{\isacharparenright}{\kern0pt}{\isacharparenright}{\kern0pt}\isasep\isanewline
}%
\SNIP{SIGA-Paper-Statements:thm:sit-ax-eqs-7}{%
{\isasymlbrakk}\isaconst{sit{\isacharunderscore}{\kern0pt}tvars}\ \isavar{D}\ \isavar{a}{\isacharsemicolon}{\kern0pt}\ \isaconst{sit{\isacharunderscore}{\kern0pt}tvars}\ \isavar{D}\ \isavar{b}{\isasymrbrakk}\ {\isasymLongrightarrow}\ \isaconst{prf{\isacharunderscore}{\kern0pt}derives{\isachardot}{\kern0pt}entails}\ {\isacharparenleft}{\kern0pt}\isaconst{sri{\isacharunderscore}{\kern0pt}host{\isachardot}{\kern0pt}sri{\isacharunderscore}{\kern0pt}derives}\ \isaconst{rku{\isacharunderscore}{\kern0pt}E}\ \isaconst{rku{\isacharunderscore}{\kern0pt}ar}\ \isaconst{rku{\isacharunderscore}{\kern0pt}ante}\ {\isacharparenleft}{\kern0pt}\isaconst{sri{\isacharunderscore}{\kern0pt}tab{\isachardot}{\kern0pt}sgf{\isacharunderscore}{\kern0pt}gfix}\ \isaconst{rku{\isacharunderscore}{\kern0pt}E}\ \isaconst{rku{\isacharunderscore}{\kern0pt}ar}{\isacharparenright}{\kern0pt}\ {\isacharparenleft}{\kern0pt}{\isasymlambda}{\isacharunderscore}{\kern0pt}\ {\isacharunderscore}{\kern0pt}{\isachardot}{\kern0pt}\ {\isacharbrackleft}{\kern0pt}{\isacharbrackright}{\kern0pt}{\isacharparenright}{\kern0pt}{\isacharparenright}{\kern0pt}\ {\isacharparenleft}{\kern0pt}\isaconst{sit{\isacharunderscore}{\kern0pt}ctx}\ \isavar{Ws}\ \isavar{D}\ \isavar{G}{\isacharparenright}{\kern0pt}\ {\isacharparenleft}{\kern0pt}\isaconst{sit{\isacharunderscore}{\kern0pt}tr}\ \isavar{Ws}\ {\isacharparenleft}{\kern0pt}\isaconst{sitEq}\ {\isacharparenleft}{\kern0pt}\isaconst{sitC}\ {\isacharparenleft}{\kern0pt}\isaconst{prRec}\ \isavar{g}\ \isavar{h}\ \isavar{h{\isacharprime}{\kern0pt}}{\isacharparenright}{\kern0pt}\ \isavar{a}\ {\isacharparenleft}{\kern0pt}\isaconst{sitS}\ \isavar{b}{\isacharparenright}{\kern0pt}{\isacharparenright}{\kern0pt}\ {\isacharparenleft}{\kern0pt}\isaconst{sitC}\ \isavar{h}\ {\isacharparenleft}{\kern0pt}\isaconst{sitC}\ \isavar{h{\isacharprime}{\kern0pt}}\ \isavar{a}\ \isavar{b}{\isacharparenright}{\kern0pt}\ {\isacharparenleft}{\kern0pt}\isaconst{sitC}\ {\isacharparenleft}{\kern0pt}\isaconst{prRec}\ \isavar{g}\ \isavar{h}\ \isavar{h{\isacharprime}{\kern0pt}}{\isacharparenright}{\kern0pt}\ \isavar{a}\ \isavar{b}{\isacharparenright}{\kern0pt}{\isacharparenright}{\kern0pt}{\isacharparenright}{\kern0pt}{\isacharparenright}{\kern0pt}}%
}%
\SNIP{SIGA-Paper-Statements:thm:sit-ax-suc-0}{%
\isakeywordONE{thm}\isamarkupfalse%
\ sit{\isacharunderscore}{\kern0pt}ax{\isacharunderscore}{\kern0pt}suc%
\isanewline%
}%
\SNIP{SIGA-Paper-Statements:thm:sit-ax-suc-1}{%
\isa{{\isasymlbrakk}\isaconst{sit{\isacharunderscore}{\kern0pt}Wok}\ \isavar{Ws}{\isacharsemicolon}{\kern0pt}\ \isaconst{sit{\isacharunderscore}{\kern0pt}tvars}\ \isavar{D}\ \isavar{a}{\isacharsemicolon}{\kern0pt}\ \isaconst{sit{\isacharunderscore}{\kern0pt}tvars}\ \isavar{D}\ \isavar{b}{\isasymrbrakk}\ {\isasymLongrightarrow}\ \isaconst{prf{\isacharunderscore}{\kern0pt}derives{\isachardot}{\kern0pt}entails}\ {\isacharparenleft}{\kern0pt}\isaconst{sri{\isacharunderscore}{\kern0pt}host{\isachardot}{\kern0pt}sri{\isacharunderscore}{\kern0pt}derives}\ \isaconst{rku{\isacharunderscore}{\kern0pt}E}\ \isaconst{rku{\isacharunderscore}{\kern0pt}ar}\ \isaconst{rku{\isacharunderscore}{\kern0pt}ante}\ {\isacharparenleft}{\kern0pt}\isaconst{sri{\isacharunderscore}{\kern0pt}tab{\isachardot}{\kern0pt}sgf{\isacharunderscore}{\kern0pt}gfix}\ \isaconst{rku{\isacharunderscore}{\kern0pt}E}\ \isaconst{rku{\isacharunderscore}{\kern0pt}ar}{\isacharparenright}{\kern0pt}\ {\isacharparenleft}{\kern0pt}{\isasymlambda}{\isacharunderscore}{\kern0pt}\ {\isacharunderscore}{\kern0pt}{\isachardot}{\kern0pt}\ {\isacharbrackleft}{\kern0pt}{\isacharbrackright}{\kern0pt}{\isacharparenright}{\kern0pt}{\isacharparenright}{\kern0pt}\ {\isacharparenleft}{\kern0pt}\isaconst{sit{\isacharunderscore}{\kern0pt}ctx}\ \isavar{Ws}\ \isavar{D}\ \isavar{G}{\isacharparenright}{\kern0pt}\ {\isacharparenleft}{\kern0pt}\isaconst{sit{\isacharunderscore}{\kern0pt}tr}\ \isavar{Ws}\ {\isacharparenleft}{\kern0pt}\isaconst{sitImp}\ {\isacharparenleft}{\kern0pt}\isaconst{sitEq}\ {\isacharparenleft}{\kern0pt}\isaconst{sitS}\ \isavar{a}{\isacharparenright}{\kern0pt}\ \isaconst{sitZ}{\isacharparenright}{\kern0pt}\ \isaconst{sitBot}{\isacharparenright}{\kern0pt}{\isacharparenright}{\kern0pt}\isasep\isanewline
}%
\SNIP{SIGA-Paper-Statements:thm:sit-ax-suc-2}{%
{\isasymlbrakk}\isaconst{sit{\isacharunderscore}{\kern0pt}Wok}\ \isavar{Ws}{\isacharsemicolon}{\kern0pt}\ \isaconst{sit{\isacharunderscore}{\kern0pt}tvars}\ \isavar{D}\ \isavar{a}{\isacharsemicolon}{\kern0pt}\ \isaconst{sit{\isacharunderscore}{\kern0pt}tvars}\ \isavar{D}\ \isavar{b}{\isasymrbrakk}\ {\isasymLongrightarrow}\ \isaconst{prf{\isacharunderscore}{\kern0pt}derives{\isachardot}{\kern0pt}entails}\ {\isacharparenleft}{\kern0pt}\isaconst{sri{\isacharunderscore}{\kern0pt}host{\isachardot}{\kern0pt}sri{\isacharunderscore}{\kern0pt}derives}\ \isaconst{rku{\isacharunderscore}{\kern0pt}E}\ \isaconst{rku{\isacharunderscore}{\kern0pt}ar}\ \isaconst{rku{\isacharunderscore}{\kern0pt}ante}\ {\isacharparenleft}{\kern0pt}\isaconst{sri{\isacharunderscore}{\kern0pt}tab{\isachardot}{\kern0pt}sgf{\isacharunderscore}{\kern0pt}gfix}\ \isaconst{rku{\isacharunderscore}{\kern0pt}E}\ \isaconst{rku{\isacharunderscore}{\kern0pt}ar}{\isacharparenright}{\kern0pt}\ {\isacharparenleft}{\kern0pt}{\isasymlambda}{\isacharunderscore}{\kern0pt}\ {\isacharunderscore}{\kern0pt}{\isachardot}{\kern0pt}\ {\isacharbrackleft}{\kern0pt}{\isacharbrackright}{\kern0pt}{\isacharparenright}{\kern0pt}{\isacharparenright}{\kern0pt}\ {\isacharparenleft}{\kern0pt}\isaconst{sit{\isacharunderscore}{\kern0pt}ctx}\ \isavar{Ws}\ \isavar{D}\ \isavar{G}{\isacharparenright}{\kern0pt}\ {\isacharparenleft}{\kern0pt}\isaconst{sit{\isacharunderscore}{\kern0pt}tr}\ \isavar{Ws}\ {\isacharparenleft}{\kern0pt}\isaconst{sitImp}\ {\isacharparenleft}{\kern0pt}\isaconst{sitEq}\ {\isacharparenleft}{\kern0pt}\isaconst{sitS}\ \isavar{a}{\isacharparenright}{\kern0pt}\ {\isacharparenleft}{\kern0pt}\isaconst{sitS}\ \isavar{b}{\isacharparenright}{\kern0pt}{\isacharparenright}{\kern0pt}\ {\isacharparenleft}{\kern0pt}\isaconst{sitEq}\ \isavar{a}\ \isavar{b}{\isacharparenright}{\kern0pt}{\isacharparenright}{\kern0pt}{\isacharparenright}{\kern0pt}}%
}%
\SNIP{SIGA-Paper-Statements:thm:sit-rgd-B-0}{%
\isakeywordONE{thm}\isamarkupfalse%
\ sit{\isacharunderscore}{\kern0pt}rgd{\isacharunderscore}{\kern0pt}B%
\isanewline%
}%
\SNIP{SIGA-Paper-Statements:thm:sit-rgd-B-1}{%
\isa{{\isasymlbrakk}\isaconst{sit{\isacharunderscore}{\kern0pt}dq}\ \isavar{A}{\isacharsemicolon}{\kern0pt}\ \isaconst{sit{\isacharunderscore}{\kern0pt}vars}\ \isavar{D}\ \isavar{A}{\isacharsemicolon}{\kern0pt}\ \isaconst{natHyps}\ \isavar{D}\ {\isacharbar}{\kern0pt}{\isasymsubseteq}{\isacharbar}{\kern0pt}\ \isavar{{\isasymGamma}}{\isasymrbrakk}\ {\isasymLongrightarrow}\ \isaconst{prf{\isacharunderscore}{\kern0pt}derives{\isachardot}{\kern0pt}entails}\ {\isacharparenleft}{\kern0pt}\isaconst{sri{\isacharunderscore}{\kern0pt}host{\isachardot}{\kern0pt}sri{\isacharunderscore}{\kern0pt}derives}\ \isaconst{rku{\isacharunderscore}{\kern0pt}E}\ \isaconst{rku{\isacharunderscore}{\kern0pt}ar}\ \isaconst{rku{\isacharunderscore}{\kern0pt}ante}\ {\isacharparenleft}{\kern0pt}\isaconst{sri{\isacharunderscore}{\kern0pt}tab{\isachardot}{\kern0pt}sgf{\isacharunderscore}{\kern0pt}gfix}\ \isaconst{rku{\isacharunderscore}{\kern0pt}E}\ \isaconst{rku{\isacharunderscore}{\kern0pt}ar}{\isacharparenright}{\kern0pt}\ {\isacharparenleft}{\kern0pt}{\isasymlambda}{\isacharunderscore}{\kern0pt}\ {\isacharunderscore}{\kern0pt}{\isachardot}{\kern0pt}\ {\isacharbrackleft}{\kern0pt}{\isacharbrackright}{\kern0pt}{\isacharparenright}{\kern0pt}{\isacharparenright}{\kern0pt}\ \isavar{{\isasymGamma}}\ {\isacharparenleft}{\kern0pt}\isaconst{sit{\isacharunderscore}{\kern0pt}rgd}\ \isavar{A}\ \isactrlbold B{\isacharparenright}{\kern0pt}}%
}%
\SNIP{SIGA-Paper-Statements:thm:sit-dar-rgd-0}{%
\isakeywordONE{thm}\isamarkupfalse%
\ sit{\isacharunderscore}{\kern0pt}dar{\isacharunderscore}{\kern0pt}rgd%
\isanewline%
}%
\SNIP{SIGA-Paper-Statements:thm:sit-dar-rgd-1}{%
\isa{{\isasymlbrakk}\isaconst{sit{\isacharunderscore}{\kern0pt}Wok}\ \isavar{Ws}{\isacharsemicolon}{\kern0pt}\ \isaconst{sit{\isacharunderscore}{\kern0pt}dar}\ \isavar{A}{\isacharsemicolon}{\kern0pt}\ \isaconst{sit{\isacharunderscore}{\kern0pt}vars}\ \isavar{D}\ \isavar{A}{\isacharsemicolon}{\kern0pt}\ \isaconst{natHyps}\ \isavar{D}\ {\isacharbar}{\kern0pt}{\isasymsubseteq}{\isacharbar}{\kern0pt}\ \isavar{{\isasymGamma}}{\isacharsemicolon}{\kern0pt}\ \isaconst{wfcW}\ {\isacharparenleft}{\kern0pt}\isaconst{wftx}\ \isaconst{rku{\isacharunderscore}{\kern0pt}E}{\isacharparenright}{\kern0pt}\ \isavar{{\isasymGamma}}{\isacharsemicolon}{\kern0pt}\ \isaconst{prf{\isacharunderscore}{\kern0pt}derives{\isachardot}{\kern0pt}entails}\ {\isacharparenleft}{\kern0pt}\isaconst{sri{\isacharunderscore}{\kern0pt}host{\isachardot}{\kern0pt}sri{\isacharunderscore}{\kern0pt}derives}\ \isaconst{rku{\isacharunderscore}{\kern0pt}E}\ \isaconst{rku{\isacharunderscore}{\kern0pt}ar}\ \isaconst{rku{\isacharunderscore}{\kern0pt}ante}\ {\isacharparenleft}{\kern0pt}\isaconst{sri{\isacharunderscore}{\kern0pt}tab{\isachardot}{\kern0pt}sgf{\isacharunderscore}{\kern0pt}gfix}\ \isaconst{rku{\isacharunderscore}{\kern0pt}E}\ \isaconst{rku{\isacharunderscore}{\kern0pt}ar}{\isacharparenright}{\kern0pt}\ {\isacharparenleft}{\kern0pt}{\isasymlambda}{\isacharunderscore}{\kern0pt}\ {\isacharunderscore}{\kern0pt}{\isachardot}{\kern0pt}\ {\isacharbrackleft}{\kern0pt}{\isacharbrackright}{\kern0pt}{\isacharparenright}{\kern0pt}{\isacharparenright}{\kern0pt}\ \isavar{{\isasymGamma}}\ {\isacharparenleft}{\kern0pt}\isaconst{sit{\isacharunderscore}{\kern0pt}tr}\ \isavar{Ws}\ \isavar{A}{\isacharparenright}{\kern0pt}{\isasymrbrakk}\ {\isasymLongrightarrow}\ \isaconst{prf{\isacharunderscore}{\kern0pt}derives{\isachardot}{\kern0pt}entails}\ {\isacharparenleft}{\kern0pt}\isaconst{sri{\isacharunderscore}{\kern0pt}host{\isachardot}{\kern0pt}sri{\isacharunderscore}{\kern0pt}derives}\ \isaconst{rku{\isacharunderscore}{\kern0pt}E}\ \isaconst{rku{\isacharunderscore}{\kern0pt}ar}\ \isaconst{rku{\isacharunderscore}{\kern0pt}ante}\ {\isacharparenleft}{\kern0pt}\isaconst{sri{\isacharunderscore}{\kern0pt}tab{\isachardot}{\kern0pt}sgf{\isacharunderscore}{\kern0pt}gfix}\ \isaconst{rku{\isacharunderscore}{\kern0pt}E}\ \isaconst{rku{\isacharunderscore}{\kern0pt}ar}{\isacharparenright}{\kern0pt}\ {\isacharparenleft}{\kern0pt}{\isasymlambda}{\isacharunderscore}{\kern0pt}\ {\isacharunderscore}{\kern0pt}{\isachardot}{\kern0pt}\ {\isacharbrackleft}{\kern0pt}{\isacharbrackright}{\kern0pt}{\isacharparenright}{\kern0pt}{\isacharparenright}{\kern0pt}\ \isavar{{\isasymGamma}}\ {\isacharparenleft}{\kern0pt}\isaconst{sit{\isacharunderscore}{\kern0pt}rgd}\ \isavar{A}{\isacharparenright}{\kern0pt}}%
}%
\SNIP{SIGA-Paper-Statements:thm:sit-interp-ar-0}{%
\isakeywordONE{thm}\isamarkupfalse%
\ sit{\isacharunderscore}{\kern0pt}interp{\isacharunderscore}{\kern0pt}ar%
\isanewline%
}%
\SNIP{SIGA-Paper-Statements:thm:sit-interp-ar-1}{%
\isa{{\isasymlbrakk}\isaconst{sit{\isacharunderscore}{\kern0pt}spec{\isacharunderscore}{\kern0pt}ok}\ \isavar{S}{\isacharsemicolon}{\kern0pt}\ \isaconst{sit{\isacharunderscore}{\kern0pt}derives}\ \isavar{S}\ {\isacharbraceleft}{\kern0pt}{\isacharbar}{\kern0pt}{\isacharbar}{\kern0pt}{\isacharbraceright}{\kern0pt}\ {\isacharbraceleft}{\kern0pt}{\isacharbar}{\kern0pt}{\isacharbar}{\kern0pt}{\isacharbraceright}{\kern0pt}\ \isavar{C}{\isacharsemicolon}{\kern0pt}\ \isaconst{sit{\isacharunderscore}{\kern0pt}ar}\ \isavar{C}{\isasymrbrakk}\ {\isasymLongrightarrow}\ \isaconst{prf{\isacharunderscore}{\kern0pt}derives{\isachardot}{\kern0pt}entails}\ {\isacharparenleft}{\kern0pt}\isaconst{sri{\isacharunderscore}{\kern0pt}host{\isachardot}{\kern0pt}sri{\isacharunderscore}{\kern0pt}derives}\ \isaconst{rku{\isacharunderscore}{\kern0pt}E}\ \isaconst{rku{\isacharunderscore}{\kern0pt}ar}\ \isaconst{rku{\isacharunderscore}{\kern0pt}ante}\ {\isacharparenleft}{\kern0pt}\isaconst{sri{\isacharunderscore}{\kern0pt}tab{\isachardot}{\kern0pt}sgf{\isacharunderscore}{\kern0pt}gfix}\ \isaconst{rku{\isacharunderscore}{\kern0pt}E}\ \isaconst{rku{\isacharunderscore}{\kern0pt}ar}{\isacharparenright}{\kern0pt}\ {\isacharparenleft}{\kern0pt}{\isasymlambda}{\isacharunderscore}{\kern0pt}\ {\isacharunderscore}{\kern0pt}{\isachardot}{\kern0pt}\ {\isacharbrackleft}{\kern0pt}{\isacharbrackright}{\kern0pt}{\isacharparenright}{\kern0pt}{\isacharparenright}{\kern0pt}\ {\isasymemptyset}\ {\isacharparenleft}{\kern0pt}\isaconst{sit{\isacharunderscore}{\kern0pt}rga{\isacharunderscore}{\kern0pt}fm}\ \isavar{C}{\isacharparenright}{\kern0pt}}%
}%
\SNIP{SIGA-Paper-Statements:thm:sgu-consistent-0}{%
\isakeywordONE{thm}\isamarkupfalse%
\ sgu{\isacharunderscore}{\kern0pt}consistent%
\isanewline%
}%
\SNIP{SIGA-Paper-Statements:thm:sgu-consistent-1}{%
\isa{{\isasymnot}\ \isaconst{prf{\isacharunderscore}{\kern0pt}derives{\isachardot}{\kern0pt}entails}\ {\isacharparenleft}{\kern0pt}\isaconst{sri{\isacharunderscore}{\kern0pt}host{\isachardot}{\kern0pt}sri{\isacharunderscore}{\kern0pt}derives}\ \isaconst{rku{\isacharunderscore}{\kern0pt}E}\ \isaconst{rku{\isacharunderscore}{\kern0pt}ar}\ \isaconst{rku{\isacharunderscore}{\kern0pt}ante}\ {\isacharparenleft}{\kern0pt}\isaconst{sri{\isacharunderscore}{\kern0pt}tab{\isachardot}{\kern0pt}sgf{\isacharunderscore}{\kern0pt}gfix}\ \isaconst{rku{\isacharunderscore}{\kern0pt}E}\ \isaconst{rku{\isacharunderscore}{\kern0pt}ar}{\isacharparenright}{\kern0pt}\ {\isacharparenleft}{\kern0pt}{\isasymlambda}{\isacharunderscore}{\kern0pt}\ {\isacharunderscore}{\kern0pt}{\isachardot}{\kern0pt}\ {\isacharbrackleft}{\kern0pt}{\isacharbrackright}{\kern0pt}{\isacharparenright}{\kern0pt}{\isacharparenright}{\kern0pt}\ {\isasymemptyset}\ {\isacharparenleft}{\kern0pt}\isactrlbold {\isadigit{0}}\ \isactrlbold {\isacharequal}{\kern0pt}\ \isactrlbold n{\isadigit{1}}{\isacharparenright}{\kern0pt}}%
}%
\SNIP{SIGA-Paper-Statements:thm:sit-zero-or-suc-0}{%
\isakeywordONE{thm}\isamarkupfalse%
\ sit{\isacharunderscore}{\kern0pt}zero{\isacharunderscore}{\kern0pt}or{\isacharunderscore}{\kern0pt}suc%
\isanewline%
}%
\SNIP{SIGA-Paper-Statements:thm:sit-zero-or-suc-1}{%
\isa{\isaconst{sit{\isacharunderscore}{\kern0pt}spec{\isacharunderscore}{\kern0pt}ok}\ \isavar{S}\ {\isasymLongrightarrow}\ \isaconst{sit{\isacharunderscore}{\kern0pt}derives}\ \isavar{S}\ \isavar{D}\ \isavar{G}\ \isaconst{sit{\isacharunderscore}{\kern0pt}ZS}}%
}%
\SNIP{SIGA-Paper-Statements:context:rga+59-0}{%
\isakeywordONE{context}\isamarkupfalse%
\ rga%
}%
\SNIP{SIGA-Paper-Statements:thm:sit-ZS-host-0}{%
\isakeywordONE{thm}\isamarkupfalse%
\ sit{\isacharunderscore}{\kern0pt}ZS{\isacharunderscore}{\kern0pt}host%
\isanewline%
}%
\SNIP{SIGA-Paper-Statements:thm:sit-ZS-host-1}{%
\isa{\isaconst{prf{\isacharunderscore}{\kern0pt}derives{\isachardot}{\kern0pt}entails}\ {\isacharparenleft}{\kern0pt}\isaconst{sri{\isacharunderscore}{\kern0pt}host{\isachardot}{\kern0pt}sri{\isacharunderscore}{\kern0pt}derives}\ \isaconst{rku{\isacharunderscore}{\kern0pt}E}\ \isaconst{rku{\isacharunderscore}{\kern0pt}ar}\ \isaconst{rku{\isacharunderscore}{\kern0pt}ante}\ {\isacharparenleft}{\kern0pt}\isaconst{sri{\isacharunderscore}{\kern0pt}tab{\isachardot}{\kern0pt}sgf{\isacharunderscore}{\kern0pt}gfix}\ \isaconst{rku{\isacharunderscore}{\kern0pt}E}\ \isaconst{rku{\isacharunderscore}{\kern0pt}ar}{\isacharparenright}{\kern0pt}\ {\isacharparenleft}{\kern0pt}{\isasymlambda}{\isacharunderscore}{\kern0pt}\ {\isacharunderscore}{\kern0pt}{\isachardot}{\kern0pt}\ {\isacharbrackleft}{\kern0pt}{\isacharbrackright}{\kern0pt}{\isacharparenright}{\kern0pt}{\isacharparenright}{\kern0pt}\ {\isasymemptyset}\ {\isacharparenleft}{\kern0pt}\isaconst{allq}\ {\isacharparenleft}{\kern0pt}\isactrlbold v\isactrlsub {\isadigit{0}}\ \isactrlbold {\isacharequal}{\kern0pt}\ \isactrlbold {\isadigit{0}}\ \isactrlbold {\isasymor}\ \isaconst{exq}\ {\isacharparenleft}{\kern0pt}\isaconst{trmVar}\ {\isadigit{1}}\ \isactrlbold {\isacharequal}{\kern0pt}\ \isactrlbold S\ \isactrlbold v\isactrlsub {\isadigit{0}}{\isacharparenright}{\kern0pt}{\isacharparenright}{\kern0pt}{\isacharparenright}{\kern0pt}}%
}%
\SNIP{SIGA-Paper-Statements:thm:sit-S2-clo-host-0}{%
\isakeywordONE{thm}\isamarkupfalse%
\ sit{\isacharunderscore}{\kern0pt}S{\isadigit{2}}{\isacharunderscore}{\kern0pt}clo{\isacharunderscore}{\kern0pt}host%
\isanewline%
}%
\SNIP{SIGA-Paper-Statements:thm:sit-S2-clo-host-1}{%
\isa{\isaconst{prf{\isacharunderscore}{\kern0pt}derives{\isachardot}{\kern0pt}entails}\ {\isacharparenleft}{\kern0pt}\isaconst{sri{\isacharunderscore}{\kern0pt}host{\isachardot}{\kern0pt}sri{\isacharunderscore}{\kern0pt}derives}\ \isaconst{rku{\isacharunderscore}{\kern0pt}E}\ \isaconst{rku{\isacharunderscore}{\kern0pt}ar}\ \isaconst{rku{\isacharunderscore}{\kern0pt}ante}\ {\isacharparenleft}{\kern0pt}\isaconst{sri{\isacharunderscore}{\kern0pt}tab{\isachardot}{\kern0pt}sgf{\isacharunderscore}{\kern0pt}gfix}\ \isaconst{rku{\isacharunderscore}{\kern0pt}E}\ \isaconst{rku{\isacharunderscore}{\kern0pt}ar}{\isacharparenright}{\kern0pt}\ {\isacharparenleft}{\kern0pt}{\isasymlambda}{\isacharunderscore}{\kern0pt}\ {\isacharunderscore}{\kern0pt}{\isachardot}{\kern0pt}\ {\isacharbrackleft}{\kern0pt}{\isacharbrackright}{\kern0pt}{\isacharparenright}{\kern0pt}{\isacharparenright}{\kern0pt}\ {\isasymemptyset}\ {\isacharparenleft}{\kern0pt}\isaconst{sit{\isacharunderscore}{\kern0pt}tr}\ {\isacharparenleft}{\kern0pt}\isaconst{sit{\isacharunderscore}{\kern0pt}W}\ {\isacharparenleft}{\kern0pt}\isaconst{sit{\isacharunderscore}{\kern0pt}S{\isadigit{2}}}\ \isavar{g}\ \isavar{f}{\isacharparenright}{\kern0pt}{\isacharparenright}{\kern0pt}\ {\isacharparenleft}{\kern0pt}\isaconst{sit{\isacharunderscore}{\kern0pt}CloAx}\ {\isadigit{1}}\ {\isacharparenleft}{\kern0pt}\isaconst{sit{\isacharunderscore}{\kern0pt}M}\ \isavar{g}{\isacharparenright}{\kern0pt}\ {\isacharparenleft}{\kern0pt}\isaconst{sit{\isacharunderscore}{\kern0pt}R{\isadigit{1}}}\ \isavar{g}\ \isavar{f}{\isacharparenright}{\kern0pt}{\isacharparenright}{\kern0pt}{\isacharparenright}{\kern0pt}}%
}%
\SNIP{SIGA-Paper-Statements:thm:sit-S2-inv-host-0}{%
\isakeywordONE{thm}\isamarkupfalse%
\ sit{\isacharunderscore}{\kern0pt}S{\isadigit{2}}{\isacharunderscore}{\kern0pt}inv{\isacharunderscore}{\kern0pt}host%
\isanewline%
}%
\SNIP{SIGA-Paper-Statements:thm:sit-S2-inv-host-1}{%
\isa{\isaconst{prf{\isacharunderscore}{\kern0pt}derives{\isachardot}{\kern0pt}entails}\ {\isacharparenleft}{\kern0pt}\isaconst{sri{\isacharunderscore}{\kern0pt}host{\isachardot}{\kern0pt}sri{\isacharunderscore}{\kern0pt}derives}\ \isaconst{rku{\isacharunderscore}{\kern0pt}E}\ \isaconst{rku{\isacharunderscore}{\kern0pt}ar}\ \isaconst{rku{\isacharunderscore}{\kern0pt}ante}\ {\isacharparenleft}{\kern0pt}\isaconst{sri{\isacharunderscore}{\kern0pt}tab{\isachardot}{\kern0pt}sgf{\isacharunderscore}{\kern0pt}gfix}\ \isaconst{rku{\isacharunderscore}{\kern0pt}E}\ \isaconst{rku{\isacharunderscore}{\kern0pt}ar}{\isacharparenright}{\kern0pt}\ {\isacharparenleft}{\kern0pt}{\isasymlambda}{\isacharunderscore}{\kern0pt}\ {\isacharunderscore}{\kern0pt}{\isachardot}{\kern0pt}\ {\isacharbrackleft}{\kern0pt}{\isacharbrackright}{\kern0pt}{\isacharparenright}{\kern0pt}{\isacharparenright}{\kern0pt}\ {\isasymemptyset}\ {\isacharparenleft}{\kern0pt}\isaconst{allq}\ {\isacharparenleft}{\kern0pt}\isaconst{sit{\isacharunderscore}{\kern0pt}tr}\ {\isacharparenleft}{\kern0pt}\isaconst{sit{\isacharunderscore}{\kern0pt}W}\ {\isacharparenleft}{\kern0pt}\isaconst{sit{\isacharunderscore}{\kern0pt}S{\isadigit{2}}}\ \isavar{g}\ \isavar{f}{\isacharparenright}{\kern0pt}{\isacharparenright}{\kern0pt}\ {\isacharparenleft}{\kern0pt}\isaconst{sitImp}\ {\isacharparenleft}{\kern0pt}\isaconst{sitP}\ {\isadigit{1}}\ {\isacharparenleft}{\kern0pt}\isaconst{sitV}\ {\isadigit{0}}{\isacharparenright}{\kern0pt}{\isacharparenright}{\kern0pt}\ {\isacharparenleft}{\kern0pt}\isaconst{sit{\isacharunderscore}{\kern0pt}cloF}\ {\isacharparenleft}{\kern0pt}\isaconst{sit{\isacharunderscore}{\kern0pt}M}\ \isavar{g}{\isacharparenright}{\kern0pt}\ {\isacharparenleft}{\kern0pt}\isaconst{sit{\isacharunderscore}{\kern0pt}R{\isadigit{1}}}\ \isavar{g}\ \isavar{f}{\isacharparenright}{\kern0pt}\ {\isacharparenleft}{\kern0pt}\isaconst{sitP}\ {\isadigit{1}}\ {\isacharparenleft}{\kern0pt}\isaconst{sitV}\ {\isadigit{0}}{\isacharparenright}{\kern0pt}{\isacharparenright}{\kern0pt}{\isacharparenright}{\kern0pt}{\isacharparenright}{\kern0pt}{\isacharparenright}{\kern0pt}{\isacharparenright}{\kern0pt}}%
}%
\SNIP{SIGA-Paper-Statements:context:rga+60-0}{%
\isakeywordONE{context}\isamarkupfalse%
\ rga%
}%
\SNIP{SIGA-Paper-Statements:thm:b87c-matrix-0}{%
\isakeywordONE{thm}\isamarkupfalse%
\ b{\isadigit{8}}{\isadigit{7}}c{\isacharunderscore}{\kern0pt}matrix%
\isanewline%
}%
\SNIP{SIGA-Paper-Statements:thm:b87c-matrix-1}{%
\isa{{\isacharparenleft}{\kern0pt}\isaconst{pr{\isadigit{2}}fi}\ {\isacharparenleft}{\kern0pt}\isaconst{oSeqIdx}\ \isavar{k}{\isacharparenright}{\kern0pt}\ {\isacharparenleft}{\kern0pt}\isaconst{Suc}\ \isavar{n}{\isacharparenright}{\kern0pt}\ \isavar{j}\ {\isacharequal}{\kern0pt}\ {\isadigit{0}}{\isacharparenright}{\kern0pt}\ {\isacharequal}{\kern0pt}\ {\isacharparenleft}{\kern0pt}\isaconst{b{\isadigit{8}}{\isadigit{7}}c{\isacharunderscore}{\kern0pt}it}\ {\isacharparenleft}{\kern0pt}\isaconst{b{\isadigit{8}}{\isadigit{7}}c{\isacharunderscore}{\kern0pt}c}\ \isavar{k}\ \isavar{n}{\isacharparenright}{\kern0pt}\ {\isadigit{1}}\ \isavar{j}\ {\isacharequal}{\kern0pt}\ \isaconst{OZ}{\isacharparenright}{\kern0pt}}%
}%
\SNIP{SIGA-Paper-Statements:thm:b87c-bound-0}{%
\isakeywordONE{thm}\isamarkupfalse%
\ b{\isadigit{8}}{\isadigit{7}}c{\isacharunderscore}{\kern0pt}bound%
\isanewline%
}%
\SNIP{SIGA-Paper-Statements:thm:b87c-bound-1}{%
\isa{\isaconst{pr{\isadigit{2}}fi}\ {\isacharparenleft}{\kern0pt}\isaconst{oSeqIdx}\ \isavar{k}{\isacharparenright}{\kern0pt}\ {\isacharparenleft}{\kern0pt}\isaconst{Suc}\ \isavar{n}{\isacharparenright}{\kern0pt}\ \isavar{m}\ {\isacharequal}{\kern0pt}\ {\isadigit{0}}\ {\isasymLongrightarrow}\ \isaconst{b{\isadigit{8}}{\isadigit{7}}c{\isacharunderscore}{\kern0pt}H}\ {\isacharparenleft}{\kern0pt}\isaconst{b{\isadigit{8}}{\isadigit{7}}c{\isacharunderscore}{\kern0pt}c}\ \isavar{k}\ \isavar{n}{\isacharparenright}{\kern0pt}\ {\isadigit{1}}\ {\isasymle}\ \isavar{m}\ {\isacharplus}{\kern0pt}\ {\isadigit{1}}}%
}%
\SNIP{SIGA-Paper-Statements:thm:b87c-not-thm40-0}{%
\isakeywordONE{thm}\isamarkupfalse%
\ b{\isadigit{8}}{\isadigit{7}}c{\isacharunderscore}{\kern0pt}not{\isacharunderscore}{\kern0pt}thm{\isadigit{4}}{\isadigit{0}}%
\isanewline%
}%
\SNIP{SIGA-Paper-Statements:thm:b87c-not-thm40-1}{%
\isa{{\isasymnexists}\isabound{p}{\isachardot}{\kern0pt}\ {\isasymforall}\isabound{n}{\isasymge}\isabound{p}{\isachardot}{\kern0pt}\ {\isasymexists}\isabound{j}{\isacharless}{\kern0pt}\isaconst{b{\isadigit{8}}{\isadigit{7}}c{\isacharunderscore}{\kern0pt}H}\ {\isacharparenleft}{\kern0pt}\isaconst{b{\isadigit{8}}{\isadigit{7}}c{\isacharunderscore}{\kern0pt}c}\ \isavar{k}\ \isabound{n}{\isacharparenright}{\kern0pt}\ {\isadigit{1}}{\isachardot}{\kern0pt}\ {\isasymexists}\isabound{m}{\isachardot}{\kern0pt}\ \isabound{m}\ {\isacharplus}{\kern0pt}\ {\isadigit{1}}\ {\isacharequal}{\kern0pt}\ \isabound{j}\ {\isasymand}\ \isaconst{pr{\isadigit{2}}fi}\ {\isacharparenleft}{\kern0pt}\isaconst{oSeqIdx}\ \isavar{k}{\isacharparenright}{\kern0pt}\ {\isacharparenleft}{\kern0pt}\isaconst{Suc}\ \isabound{n}{\isacharparenright}{\kern0pt}\ \isabound{m}\ {\isacharequal}{\kern0pt}\ {\isadigit{0}}}%
}%
\SNIP{SIGA-Paper-Statements:thm:b87cw-matrix-0}{%
\isakeywordONE{thm}\isamarkupfalse%
\ b{\isadigit{8}}{\isadigit{7}}cw{\isacharunderscore}{\kern0pt}matrix%
\isanewline%
}%
\SNIP{SIGA-Paper-Statements:thm:b87cw-matrix-1}{%
\isa{{\isacharparenleft}{\kern0pt}\isaconst{cpy}\ {\isacharparenleft}{\kern0pt}\isaconst{pr{\isadigit{2}}fi}\ \isaconst{seqWIdx}\ {\isacharparenleft}{\kern0pt}\isaconst{Suc}\ \isavar{n}{\isacharparenright}{\kern0pt}\ \isavar{j}{\isacharparenright}{\kern0pt}\ {\isacharequal}{\kern0pt}\ {\isadigit{0}}{\isacharparenright}{\kern0pt}\ {\isacharequal}{\kern0pt}\ {\isacharparenleft}{\kern0pt}\isaconst{b{\isadigit{8}}{\isadigit{7}}cw{\isacharunderscore}{\kern0pt}it}\ {\isacharparenleft}{\kern0pt}\isaconst{b{\isadigit{8}}{\isadigit{7}}cw{\isacharunderscore}{\kern0pt}c}\ \isavar{n}{\isacharparenright}{\kern0pt}\ {\isadigit{1}}\ \isavar{j}\ {\isacharequal}{\kern0pt}\ \isaconst{WZ}{\isacharparenright}{\kern0pt}}%
}%
\SNIP{SIGA-Paper-Statements:thm:b87c-boundW-0}{%
\isakeywordONE{thm}\isamarkupfalse%
\ b{\isadigit{8}}{\isadigit{7}}c{\isacharunderscore}{\kern0pt}boundW%
\isanewline%
}%
\SNIP{SIGA-Paper-Statements:thm:b87c-boundW-1}{%
\isa{\isaconst{cpy}\ {\isacharparenleft}{\kern0pt}\isaconst{pr{\isadigit{2}}fi}\ \isaconst{seqWIdx}\ {\isacharparenleft}{\kern0pt}\isaconst{Suc}\ \isavar{n}{\isacharparenright}{\kern0pt}\ \isavar{m}{\isacharparenright}{\kern0pt}\ {\isacharequal}{\kern0pt}\ {\isadigit{0}}\ {\isasymLongrightarrow}\ \isaconst{b{\isadigit{8}}{\isadigit{7}}cw{\isacharunderscore}{\kern0pt}H}\ {\isacharparenleft}{\kern0pt}\isaconst{b{\isadigit{8}}{\isadigit{7}}cw{\isacharunderscore}{\kern0pt}c}\ \isavar{n}{\isacharparenright}{\kern0pt}\ {\isadigit{1}}\ {\isasymle}\ \isavar{m}\ {\isacharplus}{\kern0pt}\ {\isadigit{1}}}%
}%
\SNIP{SIGA-Paper-Statements:thm:b87c-not-thm40W-0}{%
\isakeywordONE{thm}\isamarkupfalse%
\ b{\isadigit{8}}{\isadigit{7}}c{\isacharunderscore}{\kern0pt}not{\isacharunderscore}{\kern0pt}thm{\isadigit{4}}{\isadigit{0}}W%
\isanewline%
}%
\SNIP{SIGA-Paper-Statements:thm:b87c-not-thm40W-1}{%
\isa{{\isasymnexists}\isabound{p}{\isachardot}{\kern0pt}\ {\isasymforall}\isabound{n}{\isasymge}\isabound{p}{\isachardot}{\kern0pt}\ {\isasymexists}\isabound{j}{\isacharless}{\kern0pt}\isaconst{b{\isadigit{8}}{\isadigit{7}}cw{\isacharunderscore}{\kern0pt}H}\ {\isacharparenleft}{\kern0pt}\isaconst{b{\isadigit{8}}{\isadigit{7}}cw{\isacharunderscore}{\kern0pt}c}\ \isabound{n}{\isacharparenright}{\kern0pt}\ {\isadigit{1}}{\isachardot}{\kern0pt}\ {\isasymexists}\isabound{m}{\isachardot}{\kern0pt}\ \isabound{m}\ {\isacharplus}{\kern0pt}\ {\isadigit{1}}\ {\isacharequal}{\kern0pt}\ \isabound{j}\ {\isasymand}\ \isaconst{cpy}\ {\isacharparenleft}{\kern0pt}\isaconst{pr{\isadigit{2}}fi}\ \isaconst{seqWIdx}\ {\isacharparenleft}{\kern0pt}\isaconst{Suc}\ \isabound{n}{\isacharparenright}{\kern0pt}\ \isabound{m}{\isacharparenright}{\kern0pt}\ {\isacharequal}{\kern0pt}\ {\isadigit{0}}}%
}%
\SNIP{SIGA-Paper-Statements:thm:b87c-bound-uni-0}{%
\isakeywordONE{thm}\isamarkupfalse%
\ b{\isadigit{8}}{\isadigit{7}}c{\isacharunderscore}{\kern0pt}bound{\isacharunderscore}{\kern0pt}uni%
\isanewline%
}%
\SNIP{SIGA-Paper-Statements:thm:b87c-bound-uni-1}{%
\isa{\isaconst{pr{\isadigit{2}}fi}\ \isaconst{oSeqU}\ {\isasymlangle}\isavar{k}{\isacharcomma}{\kern0pt}\isaconst{Suc}\ \isavar{n}{\isasymrangle}\ \isavar{m}\ {\isacharequal}{\kern0pt}\ {\isadigit{0}}\ {\isasymLongrightarrow}\ \isaconst{b{\isadigit{8}}{\isadigit{7}}c{\isacharunderscore}{\kern0pt}H}\ {\isacharparenleft}{\kern0pt}\isaconst{b{\isadigit{8}}{\isadigit{7}}c{\isacharunderscore}{\kern0pt}c}\ \isavar{k}\ \isavar{n}{\isacharparenright}{\kern0pt}\ {\isadigit{1}}\ {\isasymle}\ \isavar{m}\ {\isacharplus}{\kern0pt}\ {\isadigit{1}}}%
}%
\SNIP{SIGA-Paper-Statements:thm:b87c-not-thm40-uni-0}{%
\isakeywordONE{thm}\isamarkupfalse%
\ b{\isadigit{8}}{\isadigit{7}}c{\isacharunderscore}{\kern0pt}not{\isacharunderscore}{\kern0pt}thm{\isadigit{4}}{\isadigit{0}}{\isacharunderscore}{\kern0pt}uni%
\isanewline%
}%
\SNIP{SIGA-Paper-Statements:thm:b87c-not-thm40-uni-1}{%
\isa{{\isasymnexists}\isabound{p}{\isachardot}{\kern0pt}\ {\isasymforall}\isabound{n}{\isasymge}\isabound{p}{\isachardot}{\kern0pt}\ {\isasymexists}\isabound{j}{\isacharless}{\kern0pt}\isaconst{b{\isadigit{8}}{\isadigit{7}}c{\isacharunderscore}{\kern0pt}H}\ {\isacharparenleft}{\kern0pt}\isaconst{b{\isadigit{8}}{\isadigit{7}}c{\isacharunderscore}{\kern0pt}c}\ \isavar{k}\ \isabound{n}{\isacharparenright}{\kern0pt}\ {\isadigit{1}}{\isachardot}{\kern0pt}\ {\isasymexists}\isabound{m}{\isachardot}{\kern0pt}\ \isabound{m}\ {\isacharplus}{\kern0pt}\ {\isadigit{1}}\ {\isacharequal}{\kern0pt}\ \isabound{j}\ {\isasymand}\ \isaconst{pr{\isadigit{2}}fi}\ \isaconst{oSeqU}\ {\isasymlangle}\isavar{k}{\isacharcomma}{\kern0pt}\isaconst{Suc}\ \isabound{n}{\isasymrangle}\ \isabound{m}\ {\isacharequal}{\kern0pt}\ {\isadigit{0}}}%
}%
\SNIP{SIGA-Paper-Statements:thm:pr2fi-sgcLtIdx-0}{%
\isakeywordONE{thm}\isamarkupfalse%
\ pr{\isadigit{2}}fi{\isacharunderscore}{\kern0pt}sgcLtIdx%
\isanewline%
}%
\SNIP{SIGA-Paper-Statements:thm:pr2fi-sgcLtIdx-1}{%
\isa{{\isacharparenleft}{\kern0pt}\isaconst{pr{\isadigit{2}}fi}\ {\isacharparenleft}{\kern0pt}\isaconst{sgcLtIdx}\ \isavar{k}{\isacharparenright}{\kern0pt}\ \isavar{y}\ \isavar{x}\ {\isacharequal}{\kern0pt}\ {\isadigit{0}}{\isacharparenright}{\kern0pt}\ {\isacharequal}{\kern0pt}\ {\isacharparenleft}{\kern0pt}{\isacharparenleft}{\kern0pt}\isavar{y}{\isacharcomma}{\kern0pt}\ \isavar{x}{\isacharparenright}{\kern0pt}\ {\isasymin}\ \isaconst{accRelO}\ {\isacharparenleft}{\kern0pt}\isaconst{oOpCK}\ \isavar{k}{\isacharparenright}{\kern0pt}{\isacharparenright}{\kern0pt}}%
}%
\SNIP{SIGA-Paper-Statements:thm:b87c-nodesc-iff-0}{%
\isakeywordONE{thm}\isamarkupfalse%
\ b{\isadigit{8}}{\isadigit{7}}c{\isacharunderscore}{\kern0pt}nodesc{\isacharunderscore}{\kern0pt}iff%
\isanewline%
}%
\SNIP{SIGA-Paper-Statements:thm:b87c-nodesc-iff-1}{%
\isa{{\isacharparenleft}{\kern0pt}\isaconst{pr{\isadigit{2}}fi}\ {\isacharparenleft}{\kern0pt}\isaconst{sgcLtIdx}\ \isavar{k}{\isacharparenright}{\kern0pt}\ {\isacharparenleft}{\kern0pt}\isaconst{pr{\isadigit{2}}fi}\ {\isacharparenleft}{\kern0pt}\isaconst{oSeqIdx}\ \isavar{k}{\isacharparenright}{\kern0pt}\ \isavar{n}\ {\isacharparenleft}{\kern0pt}\isaconst{Suc}\ \isavar{j}{\isacharparenright}{\kern0pt}{\isacharparenright}{\kern0pt}\ {\isacharparenleft}{\kern0pt}\isaconst{pr{\isadigit{2}}fi}\ {\isacharparenleft}{\kern0pt}\isaconst{oSeqIdx}\ \isavar{k}{\isacharparenright}{\kern0pt}\ \isavar{n}\ \isavar{j}{\isacharparenright}{\kern0pt}\ {\isasymnoteq}\ {\isadigit{0}}{\isacharparenright}{\kern0pt}\ {\isacharequal}{\kern0pt}\ {\isacharparenleft}{\kern0pt}\isaconst{pr{\isadigit{2}}fi}\ {\isacharparenleft}{\kern0pt}\isaconst{oSeqIdx}\ \isavar{k}{\isacharparenright}{\kern0pt}\ \isavar{n}\ \isavar{j}\ {\isacharequal}{\kern0pt}\ {\isadigit{0}}{\isacharparenright}{\kern0pt}}%
}%
\SNIP{SIGA-Paper-Statements:thm:b87c-bound-desc-0}{%
\isakeywordONE{thm}\isamarkupfalse%
\ b{\isadigit{8}}{\isadigit{7}}c{\isacharunderscore}{\kern0pt}bound{\isacharunderscore}{\kern0pt}desc%
\isanewline%
}%
\SNIP{SIGA-Paper-Statements:thm:b87c-bound-desc-1}{%
\isa{\isaconst{pr{\isadigit{2}}fi}\ {\isacharparenleft}{\kern0pt}\isaconst{sgcLtIdx}\ \isavar{k}{\isacharparenright}{\kern0pt}\ {\isacharparenleft}{\kern0pt}\isaconst{pr{\isadigit{2}}fi}\ {\isacharparenleft}{\kern0pt}\isaconst{oSeqIdx}\ \isavar{k}{\isacharparenright}{\kern0pt}\ {\isacharparenleft}{\kern0pt}\isaconst{Suc}\ \isavar{n}{\isacharparenright}{\kern0pt}\ {\isacharparenleft}{\kern0pt}\isaconst{Suc}\ \isavar{m}{\isacharparenright}{\kern0pt}{\isacharparenright}{\kern0pt}\ {\isacharparenleft}{\kern0pt}\isaconst{pr{\isadigit{2}}fi}\ {\isacharparenleft}{\kern0pt}\isaconst{oSeqIdx}\ \isavar{k}{\isacharparenright}{\kern0pt}\ {\isacharparenleft}{\kern0pt}\isaconst{Suc}\ \isavar{n}{\isacharparenright}{\kern0pt}\ \isavar{m}{\isacharparenright}{\kern0pt}\ {\isasymnoteq}\ {\isadigit{0}}\ {\isasymLongrightarrow}\ \isaconst{b{\isadigit{8}}{\isadigit{7}}c{\isacharunderscore}{\kern0pt}H}\ {\isacharparenleft}{\kern0pt}\isaconst{b{\isadigit{8}}{\isadigit{7}}c{\isacharunderscore}{\kern0pt}c}\ \isavar{k}\ \isavar{n}{\isacharparenright}{\kern0pt}\ {\isadigit{1}}\ {\isasymle}\ \isavar{m}\ {\isacharplus}{\kern0pt}\ {\isadigit{1}}}%
}%
\SNIP{SIGA-Paper-Statements:thm:pr2fi-sgcLtUIdx-0}{%
\isakeywordONE{thm}\isamarkupfalse%
\ pr{\isadigit{2}}fi{\isacharunderscore}{\kern0pt}sgcLtUIdx%
\isanewline%
}%
\SNIP{SIGA-Paper-Statements:thm:pr2fi-sgcLtUIdx-1}{%
\isa{{\isacharparenleft}{\kern0pt}\isaconst{pr{\isadigit{2}}fi}\ \isaconst{sgcLtUIdx}\ \isavar{y}\ \isavar{x}\ {\isacharequal}{\kern0pt}\ {\isadigit{0}}{\isacharparenright}{\kern0pt}\ {\isacharequal}{\kern0pt}\ {\isacharparenleft}{\kern0pt}{\isacharparenleft}{\kern0pt}\isavar{y}{\isacharcomma}{\kern0pt}\ \isavar{x}{\isacharparenright}{\kern0pt}\ {\isasymin}\ \isaconst{accRelO}\ \isaconst{oOpC}{\isacharparenright}{\kern0pt}}%
}%
\SNIP{SIGA-Paper-Statements:thm:b87c-nodescU-iff-0}{%
\isakeywordONE{thm}\isamarkupfalse%
\ b{\isadigit{8}}{\isadigit{7}}c{\isacharunderscore}{\kern0pt}nodescU{\isacharunderscore}{\kern0pt}iff%
\isanewline%
}%
\SNIP{SIGA-Paper-Statements:thm:b87c-nodescU-iff-1}{%
\isa{{\isacharparenleft}{\kern0pt}\isaconst{pr{\isadigit{2}}fi}\ \isaconst{sgcLtUIdx}\ {\isacharparenleft}{\kern0pt}\isaconst{pr{\isadigit{2}}fi}\ \isaconst{oSeqU}\ {\isasymlangle}\isavar{k}{\isacharcomma}{\kern0pt}\isavar{n}{\isasymrangle}\ {\isacharparenleft}{\kern0pt}\isaconst{Suc}\ \isavar{j}{\isacharparenright}{\kern0pt}{\isacharparenright}{\kern0pt}\ {\isacharparenleft}{\kern0pt}\isaconst{pr{\isadigit{2}}fi}\ \isaconst{oSeqU}\ {\isasymlangle}\isavar{k}{\isacharcomma}{\kern0pt}\isavar{n}{\isasymrangle}\ \isavar{j}{\isacharparenright}{\kern0pt}\ {\isasymnoteq}\ {\isadigit{0}}{\isacharparenright}{\kern0pt}\ {\isacharequal}{\kern0pt}\ {\isacharparenleft}{\kern0pt}\isaconst{pr{\isadigit{2}}fi}\ \isaconst{oSeqU}\ {\isasymlangle}\isavar{k}{\isacharcomma}{\kern0pt}\isavar{n}{\isasymrangle}\ \isavar{j}\ {\isacharequal}{\kern0pt}\ {\isadigit{0}}{\isacharparenright}{\kern0pt}}%
}%
\SNIP{SIGA-Paper-Statements:thm:b87c-bound-descU-0}{%
\isakeywordONE{thm}\isamarkupfalse%
\ b{\isadigit{8}}{\isadigit{7}}c{\isacharunderscore}{\kern0pt}bound{\isacharunderscore}{\kern0pt}descU%
\isanewline%
}%
\SNIP{SIGA-Paper-Statements:thm:b87c-bound-descU-1}{%
\isa{\isaconst{pr{\isadigit{2}}fi}\ \isaconst{sgcLtUIdx}\ {\isacharparenleft}{\kern0pt}\isaconst{pr{\isadigit{2}}fi}\ \isaconst{oSeqU}\ {\isasymlangle}\isavar{k}{\isacharcomma}{\kern0pt}\isaconst{Suc}\ \isavar{n}{\isasymrangle}\ {\isacharparenleft}{\kern0pt}\isaconst{Suc}\ \isavar{m}{\isacharparenright}{\kern0pt}{\isacharparenright}{\kern0pt}\ {\isacharparenleft}{\kern0pt}\isaconst{pr{\isadigit{2}}fi}\ \isaconst{oSeqU}\ {\isasymlangle}\isavar{k}{\isacharcomma}{\kern0pt}\isaconst{Suc}\ \isavar{n}{\isasymrangle}\ \isavar{m}{\isacharparenright}{\kern0pt}\ {\isasymnoteq}\ {\isadigit{0}}\ {\isasymLongrightarrow}\ \isaconst{b{\isadigit{8}}{\isadigit{7}}c{\isacharunderscore}{\kern0pt}H}\ {\isacharparenleft}{\kern0pt}\isaconst{b{\isadigit{8}}{\isadigit{7}}c{\isacharunderscore}{\kern0pt}c}\ \isavar{k}\ \isavar{n}{\isacharparenright}{\kern0pt}\ {\isadigit{1}}\ {\isasymle}\ \isavar{m}\ {\isacharplus}{\kern0pt}\ {\isadigit{1}}}%
}%
\SNIP{SIGA-Paper-Statements:thm:b87c-step-0}{%
\isakeywordONE{thm}\isamarkupfalse%
\ b{\isadigit{8}}{\isadigit{7}}c{\isacharunderscore}{\kern0pt}step%
\isanewline%
}%
\SNIP{SIGA-Paper-Statements:thm:b87c-step-1}{%
\isa{{\isasymlbrakk}\isaconst{ot{\isacharunderscore}{\kern0pt}valid}\ \isavar{a}{\isacharsemicolon}{\kern0pt}\ \isaconst{ot{\isacharunderscore}{\kern0pt}cnt}\ \isavar{a}{\isacharsemicolon}{\kern0pt}\ \isavar{a}\ {\isasymnoteq}\ \isaconst{OZ}{\isasymrbrakk}\ {\isasymLongrightarrow}\ \isaconst{ot{\isacharunderscore}{\kern0pt}valid}\ {\isacharparenleft}{\kern0pt}\isaconst{b{\isadigit{8}}{\isadigit{7}}{\isacharunderscore}{\kern0pt}fs}\ \isavar{a}\ {\isacharparenleft}{\kern0pt}\isaconst{b{\isadigit{8}}{\isadigit{7}}{\isacharunderscore}{\kern0pt}num}\ \isavar{n}{\isacharparenright}{\kern0pt}{\isacharparenright}{\kern0pt}\ {\isasymand}\ \isaconst{ot{\isacharunderscore}{\kern0pt}cnt}\ {\isacharparenleft}{\kern0pt}\isaconst{b{\isadigit{8}}{\isadigit{7}}{\isacharunderscore}{\kern0pt}fs}\ \isavar{a}\ {\isacharparenleft}{\kern0pt}\isaconst{b{\isadigit{8}}{\isadigit{7}}{\isacharunderscore}{\kern0pt}num}\ \isavar{n}{\isacharparenright}{\kern0pt}{\isacharparenright}{\kern0pt}\ {\isasymand}\ \isaconst{ot{\isacharunderscore}{\kern0pt}lt}\ {\isacharparenleft}{\kern0pt}\isaconst{b{\isadigit{8}}{\isadigit{7}}{\isacharunderscore}{\kern0pt}fs}\ \isavar{a}\ {\isacharparenleft}{\kern0pt}\isaconst{b{\isadigit{8}}{\isadigit{7}}{\isacharunderscore}{\kern0pt}num}\ \isavar{n}{\isacharparenright}{\kern0pt}{\isacharparenright}{\kern0pt}\ \isavar{a}}%
}%
\SNIP{SIGA-Paper-Statements:thm:ot-wf-cnt-0}{%
\isakeywordONE{thm}\isamarkupfalse%
\ ot{\isacharunderscore}{\kern0pt}wf{\isacharunderscore}{\kern0pt}cnt%
\isanewline%
}%
\SNIP{SIGA-Paper-Statements:thm:ot-wf-cnt-1}{%
\isa{\isaconst{wf}\ {\isacharbraceleft}{\kern0pt}{\isacharparenleft}{\kern0pt}\isabound{a}{\isacharcomma}{\kern0pt}\ \isabound{b}{\isacharparenright}{\kern0pt}{\isachardot}{\kern0pt}\ \isaconst{ot{\isacharunderscore}{\kern0pt}valid}\ \isabound{a}\ {\isasymand}\ \isaconst{ot{\isacharunderscore}{\kern0pt}valid}\ \isabound{b}\ {\isasymand}\ \isaconst{ot{\isacharunderscore}{\kern0pt}cnt}\ \isabound{a}\ {\isasymand}\ \isaconst{ot{\isacharunderscore}{\kern0pt}cnt}\ \isabound{b}\ {\isasymand}\ \isaconst{ot{\isacharunderscore}{\kern0pt}lt}\ \isabound{a}\ \isabound{b}{\isacharbraceright}{\kern0pt}}%
}%
\SNIP{SIGA-Paper-Statements:thm:b87c-H-unf-0}{%
\isakeywordONE{thm}\isamarkupfalse%
\ b{\isadigit{8}}{\isadigit{7}}c{\isacharunderscore}{\kern0pt}H{\isacharunderscore}{\kern0pt}unf%
\isanewline%
}%
\SNIP{SIGA-Paper-Statements:thm:b87c-H-unf-1}{%
\isa{{\isasymlbrakk}\isaconst{ot{\isacharunderscore}{\kern0pt}valid}\ \isavar{a}{\isacharsemicolon}{\kern0pt}\ \isaconst{ot{\isacharunderscore}{\kern0pt}cnt}\ \isavar{a}{\isacharsemicolon}{\kern0pt}\ \isavar{a}\ {\isasymnoteq}\ \isaconst{OZ}{\isasymrbrakk}\ {\isasymLongrightarrow}\ \isaconst{b{\isadigit{8}}{\isadigit{7}}c{\isacharunderscore}{\kern0pt}H}\ \isavar{a}\ \isavar{n}\ {\isacharequal}{\kern0pt}\ \isaconst{b{\isadigit{8}}{\isadigit{7}}c{\isacharunderscore}{\kern0pt}H}\ {\isacharparenleft}{\kern0pt}\isaconst{b{\isadigit{8}}{\isadigit{7}}{\isacharunderscore}{\kern0pt}fs}\ \isavar{a}\ {\isacharparenleft}{\kern0pt}\isaconst{b{\isadigit{8}}{\isadigit{7}}{\isacharunderscore}{\kern0pt}num}\ \isavar{n}{\isacharparenright}{\kern0pt}{\isacharparenright}{\kern0pt}\ {\isacharparenleft}{\kern0pt}\isaconst{Suc}\ \isavar{n}{\isacharparenright}{\kern0pt}}%
}%
\SNIP{SIGA-Paper-Statements:thm:b87c-H-core-0}{%
\isakeywordONE{thm}\isamarkupfalse%
\ b{\isadigit{8}}{\isadigit{7}}c{\isacharunderscore}{\kern0pt}H{\isacharunderscore}{\kern0pt}core%
\isanewline%
}%
\SNIP{SIGA-Paper-Statements:thm:b87c-H-core-1}{%
\isa{{\isasymlbrakk}\isaconst{ot{\isacharunderscore}{\kern0pt}valid}\ \isavar{a}{\isacharsemicolon}{\kern0pt}\ \isaconst{ot{\isacharunderscore}{\kern0pt}cnt}\ \isavar{a}{\isasymrbrakk}\ {\isasymLongrightarrow}\ \isavar{n}\ {\isasymle}\ \isaconst{b{\isadigit{8}}{\isadigit{7}}c{\isacharunderscore}{\kern0pt}H}\ \isavar{a}\ \isavar{n}\ {\isasymand}\ \isaconst{b{\isadigit{8}}{\isadigit{7}}c{\isacharunderscore}{\kern0pt}it}\ \isavar{a}\ \isavar{n}\ {\isacharparenleft}{\kern0pt}\isaconst{b{\isadigit{8}}{\isadigit{7}}c{\isacharunderscore}{\kern0pt}H}\ \isavar{a}\ \isavar{n}\ {\isacharminus}{\kern0pt}\ \isavar{n}{\isacharparenright}{\kern0pt}\ {\isacharequal}{\kern0pt}\ \isaconst{OZ}\ {\isasymand}\ {\isacharparenleft}{\kern0pt}{\isasymforall}\isabound{i}{\isacharless}{\kern0pt}\isaconst{b{\isadigit{8}}{\isadigit{7}}c{\isacharunderscore}{\kern0pt}H}\ \isavar{a}\ \isavar{n}\ {\isacharminus}{\kern0pt}\ \isavar{n}{\isachardot}{\kern0pt}\ \isaconst{b{\isadigit{8}}{\isadigit{7}}c{\isacharunderscore}{\kern0pt}it}\ \isavar{a}\ \isavar{n}\ \isabound{i}\ {\isasymnoteq}\ \isaconst{OZ}{\isacharparenright}{\kern0pt}}%
}%
\SNIP{SIGA-Paper-Statements:thm:b87c-lem36a-0}{%
\isakeywordONE{thm}\isamarkupfalse%
\ b{\isadigit{8}}{\isadigit{7}}c{\isacharunderscore}{\kern0pt}lem{\isadigit{3}}{\isadigit{6}}a%
\isanewline%
}%
\SNIP{SIGA-Paper-Statements:thm:b87c-lem36a-1}{%
\isa{{\isasymlbrakk}\isaconst{ot{\isacharunderscore}{\kern0pt}valid}\ \isavar{a}{\isacharsemicolon}{\kern0pt}\ \isaconst{ot{\isacharunderscore}{\kern0pt}cnt}\ \isavar{a}{\isacharsemicolon}{\kern0pt}\ \isavar{a}\ {\isasymnoteq}\ \isaconst{OZ}{\isasymrbrakk}\ {\isasymLongrightarrow}\ \isaconst{b{\isadigit{8}}{\isadigit{7}}c{\isacharunderscore}{\kern0pt}H}\ \isavar{a}\ \isavar{n}\ {\isacharequal}{\kern0pt}\ {\isacharparenleft}{\kern0pt}LEAST\ \isabound{k}{\isachardot}{\kern0pt}\ \isavar{n}\ {\isacharless}{\kern0pt}\ \isabound{k}\ {\isasymand}\ \isaconst{b{\isadigit{8}}{\isadigit{7}}c{\isacharunderscore}{\kern0pt}it}\ \isavar{a}\ \isavar{n}\ {\isacharparenleft}{\kern0pt}\isabound{k}\ {\isacharminus}{\kern0pt}\ \isavar{n}{\isacharparenright}{\kern0pt}\ {\isacharequal}{\kern0pt}\ \isaconst{OZ}{\isacharparenright}{\kern0pt}}%
}%
\SNIP{SIGA-Paper-Statements:thm:b87cw-lem36a-0}{%
\isakeywordONE{thm}\isamarkupfalse%
\ b{\isadigit{8}}{\isadigit{7}}cw{\isacharunderscore}{\kern0pt}lem{\isadigit{3}}{\isadigit{6}}a%
\isanewline%
}%
\SNIP{SIGA-Paper-Statements:thm:b87cw-lem36a-1}{%
\isa{{\isasymlbrakk}\isaconst{otw{\isacharunderscore}{\kern0pt}valid}\ \isavar{a}{\isacharsemicolon}{\kern0pt}\ \isaconst{b{\isadigit{8}}{\isadigit{7}}w{\isacharunderscore}{\kern0pt}top{\isadigit{0}}}\ \isavar{a}{\isacharsemicolon}{\kern0pt}\ \isavar{a}\ {\isasymnoteq}\ \isaconst{WZ}{\isasymrbrakk}\ {\isasymLongrightarrow}\ \isaconst{b{\isadigit{8}}{\isadigit{7}}cw{\isacharunderscore}{\kern0pt}H}\ \isavar{a}\ \isavar{n}\ {\isacharequal}{\kern0pt}\ {\isacharparenleft}{\kern0pt}LEAST\ \isabound{k}{\isachardot}{\kern0pt}\ \isavar{n}\ {\isacharless}{\kern0pt}\ \isabound{k}\ {\isasymand}\ \isaconst{b{\isadigit{8}}{\isadigit{7}}cw{\isacharunderscore}{\kern0pt}it}\ \isavar{a}\ \isavar{n}\ {\isacharparenleft}{\kern0pt}\isabound{k}\ {\isacharminus}{\kern0pt}\ \isavar{n}{\isacharparenright}{\kern0pt}\ {\isacharequal}{\kern0pt}\ \isaconst{WZ}{\isacharparenright}{\kern0pt}}%
}%
\SNIP{SIGA-Paper-Statements:thm:b87c-H-num-0}{%
\isakeywordONE{thm}\isamarkupfalse%
\ b{\isadigit{8}}{\isadigit{7}}c{\isacharunderscore}{\kern0pt}H{\isacharunderscore}{\kern0pt}num%
\isanewline%
}%
\SNIP{SIGA-Paper-Statements:thm:b87c-H-num-1}{%
\isa{\isaconst{b{\isadigit{8}}{\isadigit{7}}c{\isacharunderscore}{\kern0pt}H}\ {\isacharparenleft}{\kern0pt}\isaconst{b{\isadigit{8}}{\isadigit{7}}{\isacharunderscore}{\kern0pt}num}\ \isavar{i}{\isacharparenright}{\kern0pt}\ \isavar{m}\ {\isacharequal}{\kern0pt}\ \isavar{i}\ {\isacharplus}{\kern0pt}\ \isavar{m}}%
}%
\SNIP{SIGA-Paper-Statements:thm:b87c-test-D01-0}{%
\isakeywordONE{thm}\isamarkupfalse%
\ b{\isadigit{8}}{\isadigit{7}}c{\isacharunderscore}{\kern0pt}test{\isacharunderscore}{\kern0pt}D{\isadigit{0}}{\isadigit{1}}%
\isanewline%
}%
\SNIP{SIGA-Paper-Statements:thm:b87c-test-D01-1}{%
\isa{\isaconst{b{\isadigit{8}}{\isadigit{7}}c{\isacharunderscore}{\kern0pt}H}\ {\isacharparenleft}{\kern0pt}\isaconst{OP}\ {\isadigit{0}}\ \isaconst{ot{\isacharunderscore}{\kern0pt}one}\ \isaconst{OZ}{\isacharparenright}{\kern0pt}\ \isavar{n}\ {\isacharequal}{\kern0pt}\ {\isadigit{2}}\ {\isacharasterisk}{\kern0pt}\ \isavar{n}\ {\isacharplus}{\kern0pt}\ {\isadigit{2}}}%
}%
\SNIP{SIGA-Paper-Statements:thm:b87c-c-cnk-0}{%
\isakeywordONE{thm}\isamarkupfalse%
\ b{\isadigit{8}}{\isadigit{7}}c{\isacharunderscore}{\kern0pt}c{\isacharunderscore}{\kern0pt}cnk%
\isanewline%
}%
\SNIP{SIGA-Paper-Statements:thm:b87c-c-cnk-1}{%
\isa{\isaconst{b{\isadigit{8}}{\isadigit{7}}c{\isacharunderscore}{\kern0pt}c}\ \isavar{k}\ \isavar{n}\ {\isacharequal}{\kern0pt}\ \isaconst{otw{\isacharunderscore}{\kern0pt}cnk}\ \isavar{k}\ {\isacharparenleft}{\kern0pt}\isaconst{Suc}\ \isavar{n}{\isacharparenright}{\kern0pt}}%
}%
\SNIP{SIGA-Paper-Statements:thm:b87cw-c-seq-0}{%
\isakeywordONE{thm}\isamarkupfalse%
\ b{\isadigit{8}}{\isadigit{7}}cw{\isacharunderscore}{\kern0pt}c{\isacharunderscore}{\kern0pt}seq%
\isanewline%
}%
\SNIP{SIGA-Paper-Statements:thm:b87cw-c-seq-1}{%
\isa{\isaconst{b{\isadigit{8}}{\isadigit{7}}cw{\isacharunderscore}{\kern0pt}c}\ \isavar{n}\ {\isacharequal}{\kern0pt}\ \isaconst{b{\isadigit{8}}{\isadigit{7}}w{\isacharunderscore}{\kern0pt}seq}\ {\isacharparenleft}{\kern0pt}\isaconst{Suc}\ \isavar{n}{\isacharparenright}{\kern0pt}\ {\isadigit{0}}}%
}%
\SNIP{SIGA-Paper-Statements:context:rga+61-0}{%
\isakeywordONE{context}\isamarkupfalse%
\ rga%
}%
\SNIP{SIGA-Paper-Statements:thm:pr2fi-oSeq-0}{%
\isakeywordONE{thm}\isamarkupfalse%
\ pr{\isadigit{2}}fi{\isacharunderscore}{\kern0pt}oSeq%
\isanewline%
}%
\SNIP{SIGA-Paper-Statements:thm:pr2fi-oSeq-1}{%
\isa{\isaconst{ot{\isacharunderscore}{\kern0pt}dec}\ {\isacharparenleft}{\kern0pt}\isaconst{pr{\isadigit{2}}fi}\ {\isacharparenleft}{\kern0pt}\isaconst{oSeqIdx}\ \isavar{k}{\isacharparenright}{\kern0pt}\ \isavar{n}\ \isavar{j}{\isacharparenright}{\kern0pt}\ {\isacharequal}{\kern0pt}\ \isaconst{b{\isadigit{8}}{\isadigit{7}}{\isacharunderscore}{\kern0pt}seq}\ \isavar{k}\ \isavar{n}\ \isavar{j}}%
}%
\SNIP{SIGA-Paper-Statements:thm:sgcw-reading-0}{%
\isakeywordONE{thm}\isamarkupfalse%
\ sgcw{\isacharunderscore}{\kern0pt}reading%
\isanewline%
}%
\SNIP{SIGA-Paper-Statements:thm:sgcw-reading-1}{%
\isa{{\isacharparenleft}{\kern0pt}\isaconst{cpy}\ {\isacharparenleft}{\kern0pt}\isaconst{pr{\isadigit{2}}fi}\ \isaconst{seqWIdx}\ \isavar{n}\ \isavar{j}{\isacharparenright}{\kern0pt}\ {\isacharequal}{\kern0pt}\ {\isadigit{0}}{\isacharparenright}{\kern0pt}\ {\isacharequal}{\kern0pt}\ {\isacharparenleft}{\kern0pt}\isaconst{b{\isadigit{8}}{\isadigit{7}}w{\isacharunderscore}{\kern0pt}seq}\ \isavar{n}\ \isavar{j}\ {\isacharequal}{\kern0pt}\ \isaconst{WZ}{\isacharparenright}{\kern0pt}}%
}%
\SNIP{SIGA-Paper-Statements:thm:pr2fi-oSeqU-eq-0}{%
\isakeywordONE{thm}\isamarkupfalse%
\ pr{\isadigit{2}}fi{\isacharunderscore}{\kern0pt}oSeqU{\isacharunderscore}{\kern0pt}eq%
\isanewline%
}%
\SNIP{SIGA-Paper-Statements:thm:pr2fi-oSeqU-eq-1}{%
\isa{\isaconst{pr{\isadigit{2}}fi}\ \isaconst{oSeqU}\ {\isasymlangle}\isavar{k}{\isacharcomma}{\kern0pt}\isavar{n}{\isasymrangle}\ \isavar{j}\ {\isacharequal}{\kern0pt}\ \isaconst{pr{\isadigit{2}}fi}\ {\isacharparenleft}{\kern0pt}\isaconst{oSeqIdx}\ \isavar{k}{\isacharparenright}{\kern0pt}\ \isavar{n}\ \isavar{j}}%
}%
\SNIP{SIGA-Paper-Statements:thm:b87c-no-witness-0}{%
\isakeywordONE{thm}\isamarkupfalse%
\ b{\isadigit{8}}{\isadigit{7}}c{\isacharunderscore}{\kern0pt}no{\isacharunderscore}{\kern0pt}witness%
\isanewline%
}%
\SNIP{SIGA-Paper-Statements:thm:b87c-no-witness-1}{%
\isa{{\isasymnot}\ {\isacharparenleft}{\kern0pt}{\isasymexists}\isabound{j}{\isacharless}{\kern0pt}\isaconst{b{\isadigit{8}}{\isadigit{7}}c{\isacharunderscore}{\kern0pt}H}\ {\isacharparenleft}{\kern0pt}\isaconst{b{\isadigit{8}}{\isadigit{7}}c{\isacharunderscore}{\kern0pt}c}\ \isavar{k}\ \isavar{n}{\isacharparenright}{\kern0pt}\ {\isadigit{1}}{\isachardot}{\kern0pt}\ {\isasymexists}\isabound{m}{\isachardot}{\kern0pt}\ \isabound{m}\ {\isacharplus}{\kern0pt}\ {\isadigit{1}}\ {\isacharequal}{\kern0pt}\ \isabound{j}\ {\isasymand}\ \isaconst{pr{\isadigit{2}}fi}\ {\isacharparenleft}{\kern0pt}\isaconst{oSeqIdx}\ \isavar{k}{\isacharparenright}{\kern0pt}\ {\isacharparenleft}{\kern0pt}\isaconst{Suc}\ \isavar{n}{\isacharparenright}{\kern0pt}\ \isabound{m}\ {\isacharequal}{\kern0pt}\ {\isadigit{0}}{\isacharparenright}{\kern0pt}}%
}%
\SNIP{SIGA-Paper-Statements:thm:b87c-lt-read-0}{%
\isakeywordONE{thm}\isamarkupfalse%
\ b{\isadigit{8}}{\isadigit{7}}c{\isacharunderscore}{\kern0pt}lt{\isacharunderscore}{\kern0pt}read%
\isanewline%
}%
\SNIP{SIGA-Paper-Statements:thm:b87c-lt-read-1}{%
\isa{{\isacharparenleft}{\kern0pt}\isaconst{pr{\isadigit{2}}fi}\ {\isacharparenleft}{\kern0pt}\isaconst{sgcLtIdx}\ \isavar{k}{\isacharparenright}{\kern0pt}\ \isavar{y}\ \isavar{x}\ {\isacharequal}{\kern0pt}\ {\isadigit{0}}{\isacharparenright}{\kern0pt}\ {\isacharequal}{\kern0pt}\ {\isacharparenleft}{\kern0pt}\isaconst{ot{\isacharunderscore}{\kern0pt}valid}\ {\isacharparenleft}{\kern0pt}\isaconst{ot{\isacharunderscore}{\kern0pt}dec}\ \isavar{y}{\isacharparenright}{\kern0pt}\ {\isasymand}\ \isaconst{ot{\isacharunderscore}{\kern0pt}valid}\ {\isacharparenleft}{\kern0pt}\isaconst{ot{\isacharunderscore}{\kern0pt}dec}\ \isavar{x}{\isacharparenright}{\kern0pt}\ {\isasymand}\ \isaconst{ot{\isacharunderscore}{\kern0pt}cnt}\ {\isacharparenleft}{\kern0pt}\isaconst{ot{\isacharunderscore}{\kern0pt}dec}\ \isavar{y}{\isacharparenright}{\kern0pt}\ {\isasymand}\ \isaconst{ot{\isacharunderscore}{\kern0pt}cnt}\ {\isacharparenleft}{\kern0pt}\isaconst{ot{\isacharunderscore}{\kern0pt}dec}\ \isavar{x}{\isacharparenright}{\kern0pt}\ {\isasymand}\ \isaconst{ot{\isacharunderscore}{\kern0pt}lvb}\ \isavar{k}\ {\isacharparenleft}{\kern0pt}\isaconst{ot{\isacharunderscore}{\kern0pt}dec}\ \isavar{y}{\isacharparenright}{\kern0pt}\ {\isasymand}\ \isaconst{ot{\isacharunderscore}{\kern0pt}lvb}\ \isavar{k}\ {\isacharparenleft}{\kern0pt}\isaconst{ot{\isacharunderscore}{\kern0pt}dec}\ \isavar{x}{\isacharparenright}{\kern0pt}\ {\isasymand}\ \isaconst{ot{\isacharunderscore}{\kern0pt}lt}\ {\isacharparenleft}{\kern0pt}\isaconst{ot{\isacharunderscore}{\kern0pt}dec}\ \isavar{y}{\isacharparenright}{\kern0pt}\ {\isacharparenleft}{\kern0pt}\isaconst{ot{\isacharunderscore}{\kern0pt}dec}\ \isavar{x}{\isacharparenright}{\kern0pt}{\isacharparenright}{\kern0pt}}%
}%
\SNIP{SIGA-Paper-Statements:thm:b87-two-0}{%
\isakeywordONE{thm}\isamarkupfalse%
\ b{\isadigit{8}}{\isadigit{7}}{\isacharunderscore}{\kern0pt}two%
\isanewline%
}%
\SNIP{SIGA-Paper-Statements:thm:b87-two-1}{%
\isa{\isaconst{ot{\isacharunderscore}{\kern0pt}valid}\ {\isacharparenleft}{\kern0pt}\isaconst{b{\isadigit{8}}{\isadigit{7}}{\isacharunderscore}{\kern0pt}seq}\ \isavar{k}\ \isavar{n}\ \isavar{j}{\isacharparenright}{\kern0pt}\ {\isasymand}\ \isaconst{ot{\isacharunderscore}{\kern0pt}cnt}\ {\isacharparenleft}{\kern0pt}\isaconst{b{\isadigit{8}}{\isadigit{7}}{\isacharunderscore}{\kern0pt}seq}\ \isavar{k}\ \isavar{n}\ \isavar{j}{\isacharparenright}{\kern0pt}\ {\isasymand}\ \isaconst{ot{\isacharunderscore}{\kern0pt}lvb}\ \isavar{k}\ {\isacharparenleft}{\kern0pt}\isaconst{b{\isadigit{8}}{\isadigit{7}}{\isacharunderscore}{\kern0pt}seq}\ \isavar{k}\ \isavar{n}\ \isavar{j}{\isacharparenright}{\kern0pt}\ {\isasymand}\ {\isacharparenleft}{\kern0pt}\isaconst{b{\isadigit{8}}{\isadigit{7}}{\isacharunderscore}{\kern0pt}seq}\ \isavar{k}\ \isavar{n}\ \isavar{j}\ {\isasymnoteq}\ \isaconst{OZ}\ {\isasymlongrightarrow}\ \isaconst{ot{\isacharunderscore}{\kern0pt}lt}\ {\isacharparenleft}{\kern0pt}\isaconst{b{\isadigit{8}}{\isadigit{7}}{\isacharunderscore}{\kern0pt}seq}\ \isavar{k}\ \isavar{n}\ {\isacharparenleft}{\kern0pt}\isaconst{Suc}\ \isavar{j}{\isacharparenright}{\kern0pt}{\isacharparenright}{\kern0pt}\ {\isacharparenleft}{\kern0pt}\isaconst{b{\isadigit{8}}{\isadigit{7}}{\isacharunderscore}{\kern0pt}seq}\ \isavar{k}\ \isavar{n}\ \isavar{j}{\isacharparenright}{\kern0pt}{\isacharparenright}{\kern0pt}}%
}%
\SNIP{SIGA-Paper-Statements:context:rga+62-0}{%
\isakeywordONE{context}\isamarkupfalse%
\ rga%
}%
\SNIP{SIGA-Paper-Statements:thm:b87c-nodesc-iff-rel-0}{%
\isakeywordONE{thm}\isamarkupfalse%
\ b{\isadigit{8}}{\isadigit{7}}c{\isacharunderscore}{\kern0pt}nodesc{\isacharunderscore}{\kern0pt}iff{\isacharunderscore}{\kern0pt}rel%
\isanewline%
}%
\SNIP{SIGA-Paper-Statements:thm:b87c-nodesc-iff-rel-1}{%
\isa{{\isacharparenleft}{\kern0pt}{\isacharparenleft}{\kern0pt}\isaconst{pr{\isadigit{2}}fi}\ {\isacharparenleft}{\kern0pt}\isaconst{oSeqIdx}\ \isavar{k}{\isacharparenright}{\kern0pt}\ \isavar{n}\ {\isacharparenleft}{\kern0pt}\isaconst{Suc}\ \isavar{j}{\isacharparenright}{\kern0pt}{\isacharcomma}{\kern0pt}\ \isaconst{pr{\isadigit{2}}fi}\ {\isacharparenleft}{\kern0pt}\isaconst{oSeqIdx}\ \isavar{k}{\isacharparenright}{\kern0pt}\ \isavar{n}\ \isavar{j}{\isacharparenright}{\kern0pt}\ {\isasymnotin}\ \isaconst{accRelO}\ {\isacharparenleft}{\kern0pt}\isaconst{oOpCK}\ \isavar{k}{\isacharparenright}{\kern0pt}{\isacharparenright}{\kern0pt}\ {\isacharequal}{\kern0pt}\ {\isacharparenleft}{\kern0pt}\isaconst{pr{\isadigit{2}}fi}\ {\isacharparenleft}{\kern0pt}\isaconst{oSeqIdx}\ \isavar{k}{\isacharparenright}{\kern0pt}\ \isavar{n}\ \isavar{j}\ {\isacharequal}{\kern0pt}\ {\isadigit{0}}{\isacharparenright}{\kern0pt}}%
}%
\SNIP{SIGA-Paper-Statements:thm:b87c-emb-fs-0}{%
\isakeywordONE{thm}\isamarkupfalse%
\ b{\isadigit{8}}{\isadigit{7}}c{\isacharunderscore}{\kern0pt}emb{\isacharunderscore}{\kern0pt}fs%
\isanewline%
}%
\SNIP{SIGA-Paper-Statements:thm:b87c-emb-fs-1}{%
\isa{\isaconst{otw{\isacharunderscore}{\kern0pt}emb}\ {\isacharparenleft}{\kern0pt}\isaconst{b{\isadigit{8}}{\isadigit{7}}{\isacharunderscore}{\kern0pt}fs}\ \isavar{x}\ \isavar{z}{\isacharparenright}{\kern0pt}\ {\isacharequal}{\kern0pt}\ \isaconst{b{\isadigit{8}}{\isadigit{7}}w{\isacharunderscore}{\kern0pt}fs}\ {\isacharparenleft}{\kern0pt}\isaconst{otw{\isacharunderscore}{\kern0pt}emb}\ \isavar{x}{\isacharparenright}{\kern0pt}\ {\isacharparenleft}{\kern0pt}\isaconst{otw{\isacharunderscore}{\kern0pt}emb}\ \isavar{z}{\isacharparenright}{\kern0pt}}%
}%
\SNIP{SIGA-Paper-Statements:thm:b87c-emb-H-0}{%
\isakeywordONE{thm}\isamarkupfalse%
\ b{\isadigit{8}}{\isadigit{7}}c{\isacharunderscore}{\kern0pt}emb{\isacharunderscore}{\kern0pt}H%
\isanewline%
}%
\SNIP{SIGA-Paper-Statements:thm:b87c-emb-H-1}{%
\isa{{\isasymlbrakk}\isaconst{ot{\isacharunderscore}{\kern0pt}valid}\ \isavar{a}{\isacharsemicolon}{\kern0pt}\ \isaconst{ot{\isacharunderscore}{\kern0pt}cnt}\ \isavar{a}{\isasymrbrakk}\ {\isasymLongrightarrow}\ \isaconst{b{\isadigit{8}}{\isadigit{7}}cw{\isacharunderscore}{\kern0pt}H}\ {\isacharparenleft}{\kern0pt}\isaconst{otw{\isacharunderscore}{\kern0pt}emb}\ \isavar{a}{\isacharparenright}{\kern0pt}\ \isavar{n}\ {\isacharequal}{\kern0pt}\ \isaconst{b{\isadigit{8}}{\isadigit{7}}c{\isacharunderscore}{\kern0pt}H}\ \isavar{a}\ \isavar{n}}%
}%
\SNIP{SIGA-Paper-Statements:thm:id1-thm40-0}{%
\isakeywordONE{thm}\isamarkupfalse%
\ id{\isadigit{1}}{\isacharunderscore}{\kern0pt}thm{\isadigit{4}}{\isadigit{0}}%
\isanewline%
}%
\SNIP{SIGA-Paper-Statements:thm:id1-thm40-1}{%
\isa{{\isasymlbrakk}\isaconst{id{\isadigit{1}}{\isacharunderscore}{\kern0pt}prv}\ {\isacharparenleft}{\kern0pt}\isaconst{FAll}\ {\isacharparenleft}{\kern0pt}\isaconst{FEx}\ \isavar{{\isasymphi}}{\isacharparenright}{\kern0pt}{\isacharparenright}{\kern0pt}{\isacharsemicolon}{\kern0pt}\ \isaconst{id{\isadigit{1}}{\isacharunderscore}{\kern0pt}sig{\isadigit{1}}}\ \isavar{{\isasymphi}}{\isasymrbrakk}\ {\isasymLongrightarrow}\ {\isasymexists}\isabound{p}{\isachardot}{\kern0pt}\ {\isasymforall}\isabound{n}{\isasymge}\isabound{p}{\isachardot}{\kern0pt}\ {\isasymexists}\isabound{k}{\isacharless}{\kern0pt}\isaconst{b{\isadigit{8}}{\isadigit{7}}c{\isacharunderscore}{\kern0pt}H}\ {\isacharparenleft}{\kern0pt}\isaconst{b{\isadigit{8}}{\isadigit{7}}c{\isacharunderscore}{\kern0pt}c}\ {\isadigit{1}}\ \isabound{n}{\isacharparenright}{\kern0pt}\ {\isadigit{1}}{\isachardot}{\kern0pt}\ \isaconst{id{\isadigit{1}}{\isacharunderscore}{\kern0pt}true}\ {\isacharparenleft}{\kern0pt}\isaconst{id{\isadigit{1}}{\isacharunderscore}{\kern0pt}inst}\ {\isacharparenleft}{\kern0pt}\isaconst{id{\isadigit{1}}{\isacharunderscore}{\kern0pt}inst}\ \isavar{{\isasymphi}}\ \isabound{k}{\isacharparenright}{\kern0pt}\ \isabound{n}{\isacharparenright}{\kern0pt}}%
}%
\SNIP{SIGA-Paper-Statements:thm:id1-not-B87-0}{%
\isakeywordONE{thm}\isamarkupfalse%
\ id{\isadigit{1}}{\isacharunderscore}{\kern0pt}not{\isacharunderscore}{\kern0pt}B{\isadigit{8}}{\isadigit{7}}%
\isanewline%
}%
\SNIP{SIGA-Paper-Statements:thm:id1-not-B87-1}{%
\isa{{\isasymnot}\ \isaconst{id{\isadigit{1}}{\isacharunderscore}{\kern0pt}prv}\ \isaconst{id{\isadigit{1}}{\isacharunderscore}{\kern0pt}B{\isadigit{8}}{\isadigit{7}}T}\ {\isasymand}\ {\isasymnot}\ \isaconst{id{\isadigit{1}}{\isacharunderscore}{\kern0pt}prv}\ \isaconst{id{\isadigit{1}}{\isacharunderscore}{\kern0pt}B{\isadigit{8}}{\isadigit{7}}S}}%
}%
\SNIP{SIGA-Paper-Statements:thm:id1-B87-shift-0}{%
\isakeywordONE{thm}\isamarkupfalse%
\ id{\isadigit{1}}{\isacharunderscore}{\kern0pt}B{\isadigit{8}}{\isadigit{7}}{\isacharunderscore}{\kern0pt}shift%
\isanewline%
}%
\SNIP{SIGA-Paper-Statements:thm:id1-B87-shift-1}{%
\isa{\isaconst{id{\isadigit{1}}{\isacharunderscore}{\kern0pt}prv}\ \isaconst{id{\isadigit{1}}{\isacharunderscore}{\kern0pt}B{\isadigit{8}}{\isadigit{7}}S}\ {\isasymLongrightarrow}\ \isaconst{id{\isadigit{1}}{\isacharunderscore}{\kern0pt}prv}\ \isaconst{id{\isadigit{1}}{\isacharunderscore}{\kern0pt}B{\isadigit{8}}{\isadigit{7}}T}}%
}%
\SNIP{SIGA-Paper-Statements:thm:id1-prv-consistent-0}{%
\isakeywordONE{thm}\isamarkupfalse%
\ id{\isadigit{1}}{\isacharunderscore}{\kern0pt}prv{\isacharunderscore}{\kern0pt}consistent%
\isanewline%
}%
\SNIP{SIGA-Paper-Statements:thm:id1-prv-consistent-1}{%
\isa{{\isasymnot}\ {\isacharparenleft}{\kern0pt}\isaconst{id{\isadigit{1}}{\isacharunderscore}{\kern0pt}prv}\ \isavar{A}\ {\isasymand}\ \isaconst{id{\isadigit{1}}{\isacharunderscore}{\kern0pt}prv}\ {\isacharparenleft}{\kern0pt}\isaconst{id{\isadigit{1}}{\isacharunderscore}{\kern0pt}neg}\ \isavar{A}{\isacharparenright}{\kern0pt}{\isacharparenright}{\kern0pt}}%
}%
\SNIP{SIGA-Paper-Statements:thm:id1-prv-sent-ctrl-0}{%
\isakeywordONE{thm}\isamarkupfalse%
\ id{\isadigit{1}}{\isacharunderscore}{\kern0pt}prv{\isacharunderscore}{\kern0pt}sent{\isacharunderscore}{\kern0pt}ctrl%
\isanewline%
}%
\SNIP{SIGA-Paper-Statements:thm:id1-prv-sent-ctrl-1}{%
\isa{{\isasymnot}\ \isaconst{id{\isadigit{1}}{\isacharunderscore}{\kern0pt}prv}\ {\isacharparenleft}{\kern0pt}\isaconst{FR}\ {\isacharparenleft}{\kern0pt}{\isasymlambda}{\isacharunderscore}{\kern0pt}{\isachardot}{\kern0pt}\ \isaconst{False}{\isacharparenright}{\kern0pt}\ {\isacharbrackleft}{\kern0pt}{\isacharbrackright}{\kern0pt}{\isacharparenright}{\kern0pt}}%
}%
\SNIP{SIGA-Paper-Statements:thm:id1-prv-ctrl-0}{%
\isakeywordONE{thm}\isamarkupfalse%
\ id{\isadigit{1}}{\isacharunderscore}{\kern0pt}prv{\isacharunderscore}{\kern0pt}ctrl%
\isanewline%
}%
\SNIP{SIGA-Paper-Statements:thm:id1-prv-ctrl-1}{%
\isa{\isaconst{id{\isadigit{1}}{\isacharunderscore}{\kern0pt}prv}\ {\isacharparenleft}{\kern0pt}\isaconst{FAll}\ {\isacharparenleft}{\kern0pt}\isaconst{FEx}\ {\isacharparenleft}{\kern0pt}\isaconst{FR}\ \isaconst{id{\isadigit{1}}{\isacharunderscore}{\kern0pt}Eq}\ {\isacharbrackleft}{\kern0pt}\isaconst{TV}\ {\isadigit{1}}{\isacharcomma}{\kern0pt}\ \isaconst{TV}\ {\isadigit{0}}{\isacharbrackright}{\kern0pt}{\isacharparenright}{\kern0pt}{\isacharparenright}{\kern0pt}{\isacharparenright}{\kern0pt}}%
}%
\SNIP{SIGA-Paper-Statements:thm:id1-pl1-sound-0}{%
\isakeywordONE{thm}\isamarkupfalse%
\ id{\isadigit{1}}{\isacharunderscore}{\kern0pt}pl{\isadigit{1}}{\isacharunderscore}{\kern0pt}sound%
\isanewline%
}%
\SNIP{SIGA-Paper-Statements:thm:id1-pl1-sound-1}{%
\isa{\isaconst{id{\isadigit{1}}{\isacharunderscore}{\kern0pt}pl{\isadigit{1}}}\ \isavar{d}\ \isavar{{\isasymGamma}}\ {\isasymLongrightarrow}\ {\isasymexists}\isabound{A}{\isacharbar}{\kern0pt}{\isasymin}{\isacharbar}{\kern0pt}\isavar{{\isasymGamma}}{\isachardot}{\kern0pt}\ \isaconst{id{\isadigit{1}}{\isacharunderscore}{\kern0pt}sat}\ \isavar{Ns}\ \isavar{Pt}\ \isavar{e}\ \isabound{A}}%
}%
\SNIP{SIGA-Paper-Statements:thm:id1s-l31a-0}{%
\isakeywordONE{thm}\isamarkupfalse%
\ id{\isadigit{1}}s{\isacharunderscore}{\kern0pt}l{\isadigit{3}}{\isadigit{1}}a%
\isanewline%
}%
\SNIP{SIGA-Paper-Statements:thm:id1s-l31a-1}{%
\isa{{\isasymlbrakk}\isaconst{id{\isadigit{1}}g{\isacharunderscore}{\kern0pt}ll}\ \isavar{k}\ \isavar{c}\ \isavar{a}{\isacharsemicolon}{\kern0pt}\ \isaconst{id{\isadigit{1}}g{\isacharunderscore}{\kern0pt}ll}\ \isavar{k}\ \isavar{a}\ \isavar{b}{\isasymrbrakk}\ {\isasymLongrightarrow}\ \isaconst{id{\isadigit{1}}g{\isacharunderscore}{\kern0pt}ll}\ \isavar{k}\ \isavar{c}\ \isavar{b}}%
}%
\SNIP{SIGA-Paper-Statements:thm:id1s-l38b-0}{%
\isakeywordONE{thm}\isamarkupfalse%
\ id{\isadigit{1}}s{\isacharunderscore}{\kern0pt}l{\isadigit{3}}{\isadigit{8}}b%
\isanewline%
}%
\SNIP{SIGA-Paper-Statements:thm:id1s-l38b-1}{%
\isa{\isaconst{Suc}\ \isavar{m}\ {\isasymle}\ \isavar{n}\ {\isasymLongrightarrow}\ \isaconst{b{\isadigit{8}}{\isadigit{7}}c{\isacharunderscore}{\kern0pt}H}\ {\isacharparenleft}{\kern0pt}\isaconst{b{\isadigit{8}}{\isadigit{7}}c{\isacharunderscore}{\kern0pt}c}\ \isavar{v}\ \isavar{m}{\isacharparenright}{\kern0pt}\ \isavar{n}\ {\isacharless}{\kern0pt}\ \isaconst{b{\isadigit{8}}{\isadigit{7}}c{\isacharunderscore}{\kern0pt}H}\ {\isacharparenleft}{\kern0pt}\isaconst{b{\isadigit{8}}{\isadigit{7}}c{\isacharunderscore}{\kern0pt}c}\ \isavar{v}\ \isavar{n}{\isacharparenright}{\kern0pt}\ {\isadigit{1}}}%
}%
\SNIP{SIGA-Paper-Statements:thm:id1i-cstage-0}{%
\isakeywordONE{thm}\isamarkupfalse%
\ id{\isadigit{1}}i{\isacharunderscore}{\kern0pt}cstage%
\isanewline%
}%
\SNIP{SIGA-Paper-Statements:thm:id1i-cstage-1}{%
\isa{\isaconst{ot{\isacharunderscore}{\kern0pt}T}\ {\isadigit{0}}\ \isavar{a}\ {\isasymLongrightarrow}\ \isaconst{id{\isadigit{1}}i{\isacharunderscore}{\kern0pt}D}\ \isavar{a}\ \isavar{m}\ \isavar{{\isasymGamma}}\ {\isacharequal}{\kern0pt}\ \isaconst{id{\isadigit{1}}i{\isacharunderscore}{\kern0pt}D{\isadigit{0}}}\ \isavar{a}\ \isavar{m}\ \isavar{{\isasymGamma}}}%
}%
\SNIP{SIGA-Paper-Statements:thm:id1i-l41a-0}{%
\isakeywordONE{thm}\isamarkupfalse%
\ id{\isadigit{1}}i{\isacharunderscore}{\kern0pt}l{\isadigit{4}}{\isadigit{1}}a%
\isanewline%
}%
\SNIP{SIGA-Paper-Statements:thm:id1i-l41a-1}{%
\isa{{\isasymlbrakk}\isaconst{id{\isadigit{1}}g{\isacharunderscore}{\kern0pt}ll}\ {\isacharparenleft}{\kern0pt}\isaconst{id{\isadigit{1}}i{\isacharunderscore}{\kern0pt}kG}\ \isavar{{\isasymGamma}}{\isacharparenright}{\kern0pt}\ \isavar{c}\ \isavar{a}{\isacharsemicolon}{\kern0pt}\ \isavar{{\isasymGamma}}\ {\isacharbar}{\kern0pt}{\isasymsubseteq}{\isacharbar}{\kern0pt}\ \isavar{{\isasymDelta}}{\isasymrbrakk}\ {\isasymLongrightarrow}\ \isaconst{id{\isadigit{1}}g{\isacharunderscore}{\kern0pt}ll}\ {\isacharparenleft}{\kern0pt}\isaconst{id{\isadigit{1}}i{\isacharunderscore}{\kern0pt}kG}\ \isavar{{\isasymDelta}}{\isacharparenright}{\kern0pt}\ \isavar{c}\ \isavar{a}}%
}%
\SNIP{SIGA-Paper-Statements:thm:id1i-l41b-0}{%
\isakeywordONE{thm}\isamarkupfalse%
\ id{\isadigit{1}}i{\isacharunderscore}{\kern0pt}l{\isadigit{4}}{\isadigit{1}}b%
\isanewline%
}%
\SNIP{SIGA-Paper-Statements:thm:id1i-l41b-1}{%
\isa{\isaconst{id{\isadigit{1}}i{\isacharunderscore}{\kern0pt}kG}\ {\isacharparenleft}{\kern0pt}\isaconst{FNNat}\ \isaconst{TZ}\ {\isasymtriangleright}\ \isavar{{\isasymGamma}}{\isacharparenright}{\kern0pt}\ {\isacharequal}{\kern0pt}\ \isaconst{id{\isadigit{1}}i{\isacharunderscore}{\kern0pt}kG}\ \isavar{{\isasymGamma}}}%
}%
\SNIP{SIGA-Paper-Statements:thm:id1i-l42a-0}{%
\isakeywordONE{thm}\isamarkupfalse%
\ id{\isadigit{1}}i{\isacharunderscore}{\kern0pt}l{\isadigit{4}}{\isadigit{2}}a%
\isanewline%
}%
\SNIP{SIGA-Paper-Statements:thm:id1i-l42a-1}{%
\isa{{\isasymlbrakk}\isaconst{id{\isadigit{1}}i{\isacharunderscore}{\kern0pt}D}\ \isavar{a}\ \isavar{m}\ \isavar{{\isasymGamma}}{\isacharsemicolon}{\kern0pt}\ \isavar{m}\ {\isasymle}\ \isavar{k}{\isacharsemicolon}{\kern0pt}\ \isavar{{\isasymGamma}}\ {\isacharbar}{\kern0pt}{\isasymsubseteq}{\isacharbar}{\kern0pt}\ \isavar{{\isasymDelta}}{\isasymrbrakk}\ {\isasymLongrightarrow}\ \isaconst{id{\isadigit{1}}i{\isacharunderscore}{\kern0pt}D}\ \isavar{a}\ \isavar{k}\ \isavar{{\isasymDelta}}}%
}%
\SNIP{SIGA-Paper-Statements:thm:id1i-l42b-0}{%
\isakeywordONE{thm}\isamarkupfalse%
\ id{\isadigit{1}}i{\isacharunderscore}{\kern0pt}l{\isadigit{4}}{\isadigit{2}}b%
\isanewline%
}%
\SNIP{SIGA-Paper-Statements:thm:id1i-l42b-1}{%
\isa{\isaconst{id{\isadigit{1}}i{\isacharunderscore}{\kern0pt}D}\ \isavar{a}\ \isavar{m}\ \isavar{{\isasymGamma}}\ {\isasymLongrightarrow}\ \isaconst{id{\isadigit{1}}i{\isacharunderscore}{\kern0pt}D}\ {\isacharparenleft}{\kern0pt}\isaconst{id{\isadigit{1}}g{\isacharunderscore}{\kern0pt}add}\ \isavar{c}\ \isavar{a}{\isacharparenright}{\kern0pt}\ \isavar{m}\ \isavar{{\isasymGamma}}}%
}%
\SNIP{SIGA-Paper-Statements:thm:id1i-l42c-0}{%
\isakeywordONE{thm}\isamarkupfalse%
\ id{\isadigit{1}}i{\isacharunderscore}{\kern0pt}l{\isadigit{4}}{\isadigit{2}}c%
\isanewline%
}%
\SNIP{SIGA-Paper-Statements:thm:id1i-l42c-1}{%
\isa{\isaconst{id{\isadigit{1}}i{\isacharunderscore}{\kern0pt}D}\ \isavar{a}\ \isavar{m}\ {\isacharparenleft}{\kern0pt}\isaconst{FNNat}\ \isaconst{TZ}\ {\isasymtriangleright}\ \isavar{{\isasymGamma}}{\isacharparenright}{\kern0pt}\ {\isasymLongrightarrow}\ \isaconst{id{\isadigit{1}}i{\isacharunderscore}{\kern0pt}D}\ \isavar{a}\ \isavar{m}\ \isavar{{\isasymGamma}}}%
}%
\SNIP{SIGA-Paper-Statements:thm:id1i-inv-0}{%
\isakeywordONE{thm}\isamarkupfalse%
\ id{\isadigit{1}}i{\isacharunderscore}{\kern0pt}inv%
\isanewline%
}%
\SNIP{SIGA-Paper-Statements:thm:id1i-inv-1}{%
\isa{{\isasymlbrakk}\isaconst{id{\isadigit{1}}i{\isacharunderscore}{\kern0pt}D}\ \isavar{a}\ \isavar{m}\ {\isacharparenleft}{\kern0pt}\isavar{C}\ {\isasymtriangleright}\ \isavar{{\isasymGamma}}{\isacharparenright}{\kern0pt}{\isacharsemicolon}{\kern0pt}\ \isaconst{id{\isadigit{1}}i{\isacharunderscore}{\kern0pt}cpd}\ \isavar{C}{\isacharsemicolon}{\kern0pt}\ {\isasymAnd}\isabound{S}{\isachardot}{\kern0pt}\ \isaconst{id{\isadigit{1}}i{\isacharunderscore}{\kern0pt}bas}\ \isabound{S}\ \isavar{C}\ {\isasymLongrightarrow}\ {\isasymexists}\isabound{B}{\isasymin}\isabound{S}{\isachardot}{\kern0pt}\ \isabound{B}\ {\isacharbar}{\kern0pt}{\isasymin}{\isacharbar}{\kern0pt}\ \isavar{X}{\isasymrbrakk}\ {\isasymLongrightarrow}\ \isaconst{id{\isadigit{1}}i{\isacharunderscore}{\kern0pt}D}\ \isavar{a}\ \isavar{m}\ {\isacharparenleft}{\kern0pt}\isavar{X}\ {\isacharbar}{\kern0pt}{\isasymunion}{\isacharbar}{\kern0pt}\ \isavar{{\isasymGamma}}{\isacharparenright}{\kern0pt}}%
}%
\SNIP{SIGA-Paper-Statements:thm:id1i-l43-and1-0}{%
\isakeywordONE{thm}\isamarkupfalse%
\ id{\isadigit{1}}i{\isacharunderscore}{\kern0pt}l{\isadigit{4}}{\isadigit{3}}{\isacharunderscore}{\kern0pt}and{\isadigit{1}}%
\isanewline%
}%
\SNIP{SIGA-Paper-Statements:thm:id1i-l43-and1-1}{%
\isa{\isaconst{id{\isadigit{1}}i{\isacharunderscore}{\kern0pt}D}\ \isavar{a}\ \isavar{m}\ {\isacharparenleft}{\kern0pt}\isaconst{FAnd}\ \isavar{A{\isadigit{0}}{\isachardot}{\kern0pt}{\isadigit{0}}}\ \isavar{A{\isadigit{1}}{\isachardot}{\kern0pt}{\isadigit{0}}}\ {\isasymtriangleright}\ \isavar{{\isasymGamma}}{\isacharparenright}{\kern0pt}\ {\isasymLongrightarrow}\ \isaconst{id{\isadigit{1}}i{\isacharunderscore}{\kern0pt}D}\ \isavar{a}\ \isavar{m}\ {\isacharparenleft}{\kern0pt}\isavar{A{\isadigit{0}}{\isachardot}{\kern0pt}{\isadigit{0}}}\ {\isasymtriangleright}\ \isavar{{\isasymGamma}}{\isacharparenright}{\kern0pt}}%
}%
\SNIP{SIGA-Paper-Statements:thm:id1i-l43-and2-0}{%
\isakeywordONE{thm}\isamarkupfalse%
\ id{\isadigit{1}}i{\isacharunderscore}{\kern0pt}l{\isadigit{4}}{\isadigit{3}}{\isacharunderscore}{\kern0pt}and{\isadigit{2}}%
\isanewline%
}%
\SNIP{SIGA-Paper-Statements:thm:id1i-l43-and2-1}{%
\isa{\isaconst{id{\isadigit{1}}i{\isacharunderscore}{\kern0pt}D}\ \isavar{a}\ \isavar{m}\ {\isacharparenleft}{\kern0pt}\isaconst{FAnd}\ \isavar{A{\isadigit{0}}{\isachardot}{\kern0pt}{\isadigit{0}}}\ \isavar{A{\isadigit{1}}{\isachardot}{\kern0pt}{\isadigit{0}}}\ {\isasymtriangleright}\ \isavar{{\isasymGamma}}{\isacharparenright}{\kern0pt}\ {\isasymLongrightarrow}\ \isaconst{id{\isadigit{1}}i{\isacharunderscore}{\kern0pt}D}\ \isavar{a}\ \isavar{m}\ {\isacharparenleft}{\kern0pt}\isavar{A{\isadigit{1}}{\isachardot}{\kern0pt}{\isadigit{0}}}\ {\isasymtriangleright}\ \isavar{{\isasymGamma}}{\isacharparenright}{\kern0pt}}%
}%
\SNIP{SIGA-Paper-Statements:thm:id1i-l43-all-0}{%
\isakeywordONE{thm}\isamarkupfalse%
\ id{\isadigit{1}}i{\isacharunderscore}{\kern0pt}l{\isadigit{4}}{\isadigit{3}}{\isacharunderscore}{\kern0pt}all%
\isanewline%
}%
\SNIP{SIGA-Paper-Statements:thm:id1i-l43-all-1}{%
\isa{\isaconst{id{\isadigit{1}}i{\isacharunderscore}{\kern0pt}D}\ \isavar{a}\ \isavar{m}\ {\isacharparenleft}{\kern0pt}\isaconst{FAll}\ \isavar{B}\ {\isasymtriangleright}\ \isavar{{\isasymGamma}}{\isacharparenright}{\kern0pt}\ {\isasymLongrightarrow}\ \isaconst{id{\isadigit{1}}i{\isacharunderscore}{\kern0pt}D}\ \isavar{a}\ \isavar{m}\ {\isacharparenleft}{\kern0pt}\isaconst{id{\isadigit{1}}{\isacharunderscore}{\kern0pt}inst}\ \isavar{B}\ \isavar{n}\ {\isasymtriangleright}\ \isavar{{\isasymGamma}}{\isacharparenright}{\kern0pt}}%
}%
\SNIP{SIGA-Paper-Statements:thm:id1i-l44-0}{%
\isakeywordONE{thm}\isamarkupfalse%
\ id{\isadigit{1}}i{\isacharunderscore}{\kern0pt}l{\isadigit{4}}{\isadigit{4}}%
\isanewline%
}%
\SNIP{SIGA-Paper-Statements:thm:id1i-l44-1}{%
\isa{{\isasymlbrakk}\isaconst{id{\isadigit{1}}i{\isacharunderscore}{\kern0pt}red}\ \isavar{C}{\isacharsemicolon}{\kern0pt}\ \isaconst{id{\isadigit{1}}{\isacharunderscore}{\kern0pt}sent}\ \isavar{C}{\isacharsemicolon}{\kern0pt}\ \isaconst{id{\isadigit{1}}{\isacharunderscore}{\kern0pt}len}\ \isavar{C}\ {\isasymle}\ \isavar{m}{\isacharsemicolon}{\kern0pt}\ \isaconst{id{\isadigit{1}}i{\isacharunderscore}{\kern0pt}D}\ \isavar{a}\ \isavar{m}\ {\isacharparenleft}{\kern0pt}\isaconst{id{\isadigit{1}}{\isacharunderscore}{\kern0pt}neg}\ \isavar{C}\ {\isasymtriangleright}\ \isavar{{\isasymGamma}{\isadigit{0}}{\isachardot}{\kern0pt}{\isadigit{0}}}{\isacharparenright}{\kern0pt}{\isacharsemicolon}{\kern0pt}\ \isaconst{id{\isadigit{1}}i{\isacharunderscore}{\kern0pt}D}\ \isavar{b}\ \isavar{m}\ {\isacharparenleft}{\kern0pt}\isavar{C}\ {\isasymtriangleright}\ \isavar{{\isasymGamma}}{\isacharparenright}{\kern0pt}{\isasymrbrakk}\ {\isasymLongrightarrow}\ \isaconst{id{\isadigit{1}}i{\isacharunderscore}{\kern0pt}D}\ {\isacharparenleft}{\kern0pt}\isaconst{id{\isadigit{1}}g{\isacharunderscore}{\kern0pt}add}\ \isavar{a}\ \isavar{b}{\isacharparenright}{\kern0pt}\ \isavar{m}\ {\isacharparenleft}{\kern0pt}\isavar{{\isasymGamma}{\isadigit{0}}{\isachardot}{\kern0pt}{\isadigit{0}}}\ {\isacharbar}{\kern0pt}{\isasymunion}{\isacharbar}{\kern0pt}\ \isavar{{\isasymGamma}}{\isacharparenright}{\kern0pt}}%
}%
\SNIP{SIGA-Paper-Statements:thm:id1i-l45-0}{%
\isakeywordONE{thm}\isamarkupfalse%
\ id{\isadigit{1}}i{\isacharunderscore}{\kern0pt}l{\isadigit{4}}{\isadigit{5}}%
\isanewline%
}%
\SNIP{SIGA-Paper-Statements:thm:id1i-l45-1}{%
\isa{{\isasymlbrakk}\isaconst{id{\isadigit{1}}i{\isacharunderscore}{\kern0pt}D}\ \isavar{a}\ {\isacharparenleft}{\kern0pt}\isaconst{Suc}\ \isavar{m}{\isacharparenright}{\kern0pt}\ \isavar{{\isasymGamma}}{\isacharsemicolon}{\kern0pt}\ \isaconst{ot{\isacharunderscore}{\kern0pt}T}\ {\isadigit{1}}\ \isavar{a}{\isacharsemicolon}{\kern0pt}\ {\isadigit{0}}\ {\isacharless}{\kern0pt}\ \isavar{m}{\isasymrbrakk}\ {\isasymLongrightarrow}\ \isaconst{id{\isadigit{1}}i{\isacharunderscore}{\kern0pt}D}\ {\isacharparenleft}{\kern0pt}\isaconst{OP}\ {\isadigit{1}}\ \isavar{a}\ \isaconst{OZ}{\isacharparenright}{\kern0pt}\ \isavar{m}\ \isavar{{\isasymGamma}}}%
}%
\SNIP{SIGA-Paper-Statements:thm:id1i-l45-it-0}{%
\isakeywordONE{thm}\isamarkupfalse%
\ id{\isadigit{1}}i{\isacharunderscore}{\kern0pt}l{\isadigit{4}}{\isadigit{5}}{\isacharunderscore}{\kern0pt}it%
\isanewline%
}%
\SNIP{SIGA-Paper-Statements:thm:id1i-l45-it-1}{%
\isa{{\isasymlbrakk}\isaconst{id{\isadigit{1}}i{\isacharunderscore}{\kern0pt}D}\ {\isacharparenleft}{\kern0pt}\isaconst{b{\isadigit{8}}{\isadigit{7}}c{\isacharunderscore}{\kern0pt}D}\ {\isadigit{1}}\ \isavar{j}\ \isaconst{OZ}{\isacharparenright}{\kern0pt}\ {\isacharparenleft}{\kern0pt}\isavar{m}\ {\isacharplus}{\kern0pt}\ \isavar{i}{\isacharparenright}{\kern0pt}\ \isavar{{\isasymGamma}}{\isacharsemicolon}{\kern0pt}\ {\isadigit{0}}\ {\isacharless}{\kern0pt}\ \isavar{m}{\isasymrbrakk}\ {\isasymLongrightarrow}\ \isaconst{id{\isadigit{1}}i{\isacharunderscore}{\kern0pt}D}\ {\isacharparenleft}{\kern0pt}\isaconst{b{\isadigit{8}}{\isadigit{7}}c{\isacharunderscore}{\kern0pt}D}\ {\isadigit{1}}\ {\isacharparenleft}{\kern0pt}\isavar{j}\ {\isacharplus}{\kern0pt}\ \isavar{i}{\isacharparenright}{\kern0pt}\ \isaconst{OZ}{\isacharparenright}{\kern0pt}\ \isavar{m}\ \isavar{{\isasymGamma}}}%
}%
\SNIP{SIGA-Paper-Statements:thm:id1i-l46-0}{%
\isakeywordONE{thm}\isamarkupfalse%
\ id{\isadigit{1}}i{\isacharunderscore}{\kern0pt}l{\isadigit{4}}{\isadigit{6}}%
\isanewline%
}%
\SNIP{SIGA-Paper-Statements:thm:id1i-l46-1}{%
\isa{{\isasymlbrakk}\isaconst{id{\isadigit{1}}i{\isacharunderscore}{\kern0pt}D}\ \isavar{a}\ {\isadigit{1}}\ \isavar{{\isasymGamma}}{\isacharsemicolon}{\kern0pt}\ {\isasymforall}\isabound{A}{\isacharbar}{\kern0pt}{\isasymin}{\isacharbar}{\kern0pt}\isavar{{\isasymGamma}}{\isachardot}{\kern0pt}\ \isaconst{id{\isadigit{1}}{\isacharunderscore}{\kern0pt}sent}\ \isabound{A}\ {\isasymand}\ \isaconst{id{\isadigit{1}}{\isacharunderscore}{\kern0pt}pos{\isadigit{0}}}\ \isabound{A}{\isasymrbrakk}\ {\isasymLongrightarrow}\ \isaconst{id{\isadigit{1}}i{\isacharunderscore}{\kern0pt}D}\ {\isacharparenleft}{\kern0pt}\isaconst{OP}\ {\isadigit{0}}\ \isavar{a}\ \isaconst{OZ}{\isacharparenright}{\kern0pt}\ {\isadigit{1}}\ \isavar{{\isasymGamma}}}%
}%
\SNIP{SIGA-Paper-Statements:thm:id1i-l47-0}{%
\isakeywordONE{thm}\isamarkupfalse%
\ id{\isadigit{1}}i{\isacharunderscore}{\kern0pt}l{\isadigit{4}}{\isadigit{7}}%
\isanewline%
}%
\SNIP{SIGA-Paper-Statements:thm:id1i-l47-1}{%
\isa{{\isasymlbrakk}\isaconst{id{\isadigit{1}}i{\isacharunderscore}{\kern0pt}D}\ \isavar{a}\ {\isadigit{1}}\ {\isacharparenleft}{\kern0pt}\isaconst{fset{\isacharunderscore}{\kern0pt}of{\isacharunderscore}{\kern0pt}list}\ {\isacharparenleft}{\kern0pt}\isaconst{map}\ {\isacharparenleft}{\kern0pt}{\isasymlambda}\isabound{i}{\isachardot}{\kern0pt}\ \isaconst{FNNat}\ {\isacharparenleft}{\kern0pt}\isaconst{id{\isadigit{1}}{\isacharunderscore}{\kern0pt}num}\ \isabound{i}{\isacharparenright}{\kern0pt}{\isacharparenright}{\kern0pt}\ \isavar{is}{\isacharparenright}{\kern0pt}\ {\isacharbar}{\kern0pt}{\isasymunion}{\isacharbar}{\kern0pt}\ \isavar{{\isasymGamma}}{\isacharparenright}{\kern0pt}{\isacharsemicolon}{\kern0pt}\ {\isasymforall}\isabound{A}{\isacharbar}{\kern0pt}{\isasymin}{\isacharbar}{\kern0pt}\isavar{{\isasymGamma}}{\isachardot}{\kern0pt}\ \isaconst{id{\isadigit{1}}{\isacharunderscore}{\kern0pt}LNp}\ \isabound{A}\ {\isasymand}\ \isaconst{id{\isadigit{1}}{\isacharunderscore}{\kern0pt}sent}\ \isabound{A}{\isacharsemicolon}{\kern0pt}\ {\isadigit{2}}\ {\isasymle}\ \isavar{n}{\isacharsemicolon}{\kern0pt}\ {\isasymforall}\isabound{i}{\isasymin}\isaconst{set}\ \isavar{is}{\isachardot}{\kern0pt}\ {\isadigit{3}}\ {\isacharasterisk}{\kern0pt}\ \isabound{i}\ {\isasymle}\ \isavar{n}{\isasymrbrakk}\ {\isasymLongrightarrow}\ \isaconst{id{\isadigit{1}}{\isacharunderscore}{\kern0pt}modk}\ \isavar{{\isasymGamma}}\ {\isacharparenleft}{\kern0pt}\isaconst{b{\isadigit{8}}{\isadigit{7}}c{\isacharunderscore}{\kern0pt}H}\ {\isacharparenleft}{\kern0pt}\isaconst{OP}\ {\isadigit{0}}\ \isavar{a}\ \isaconst{OZ}{\isacharparenright}{\kern0pt}\ \isavar{n}{\isacharparenright}{\kern0pt}}%
}%
\SNIP{SIGA-Paper-Statements:thm:id1i-l47-gen-0}{%
\isakeywordONE{thm}\isamarkupfalse%
\ id{\isadigit{1}}i{\isacharunderscore}{\kern0pt}l{\isadigit{4}}{\isadigit{7}}{\isacharunderscore}{\kern0pt}gen%
\isanewline%
}%
\SNIP{SIGA-Paper-Statements:thm:id1i-l47-gen-1}{%
\isa{{\isasymlbrakk}\isaconst{id{\isadigit{1}}i{\isacharunderscore}{\kern0pt}D}\ \isavar{a}\ \isavar{m}\ \isavar{{\isasymTheta}}{\isacharsemicolon}{\kern0pt}\ \isavar{m}\ {\isacharequal}{\kern0pt}\ {\isadigit{1}}{\isacharsemicolon}{\kern0pt}\ \isavar{{\isasymTheta}}\ {\isacharequal}{\kern0pt}\ \isavar{I}\ {\isacharbar}{\kern0pt}{\isasymunion}{\isacharbar}{\kern0pt}\ \isavar{{\isasymGamma}}{\isacharsemicolon}{\kern0pt}\ \isaconst{id{\isadigit{1}}i{\isacharunderscore}{\kern0pt}negs}\ \isavar{I}\ \isavar{n}{\isacharsemicolon}{\kern0pt}\ \isaconst{id{\isadigit{1}}i{\isacharunderscore}{\kern0pt}Lp}\ \isavar{{\isasymGamma}}{\isacharsemicolon}{\kern0pt}\ {\isadigit{2}}\ {\isasymle}\ \isavar{n}{\isasymrbrakk}\ {\isasymLongrightarrow}\ \isaconst{id{\isadigit{1}}{\isacharunderscore}{\kern0pt}modk}\ \isavar{{\isasymGamma}}\ {\isacharparenleft}{\kern0pt}\isaconst{b{\isadigit{8}}{\isadigit{7}}c{\isacharunderscore}{\kern0pt}H}\ {\isacharparenleft}{\kern0pt}\isaconst{OP}\ {\isadigit{0}}\ \isavar{a}\ \isaconst{OZ}{\isacharparenright}{\kern0pt}\ \isavar{n}{\isacharparenright}{\kern0pt}}%
}%
\SNIP{SIGA-Paper-Statements:thm:id1i-l48-0}{%
\isakeywordONE{thm}\isamarkupfalse%
\ id{\isadigit{1}}i{\isacharunderscore}{\kern0pt}l{\isadigit{4}}{\isadigit{8}}%
\isanewline%
}%
\SNIP{SIGA-Paper-Statements:thm:id1i-l48-1}{%
\isa{{\isasymlbrakk}\isaconst{id{\isadigit{1}}i{\isacharunderscore}{\kern0pt}D}\ {\isacharparenleft}{\kern0pt}\isaconst{b{\isadigit{8}}{\isadigit{7}}c{\isacharunderscore}{\kern0pt}D}\ {\isadigit{1}}\ \isavar{m}\ \isaconst{OZ}{\isacharparenright}{\kern0pt}\ {\isadigit{1}}\ {\isacharbraceleft}{\kern0pt}{\isacharbar}{\kern0pt}\isaconst{id{\isadigit{1}}{\isacharunderscore}{\kern0pt}rN}\ {\isacharparenleft}{\kern0pt}\isaconst{FAll}\ {\isacharparenleft}{\kern0pt}\isaconst{FEx}\ \isavar{{\isasymphi}}{\isacharparenright}{\kern0pt}{\isacharparenright}{\kern0pt}{\isacharbar}{\kern0pt}{\isacharbraceright}{\kern0pt}{\isacharsemicolon}{\kern0pt}\ \isavar{m}\ {\isasymnoteq}\ {\isadigit{0}}{\isacharsemicolon}{\kern0pt}\ \isaconst{id{\isadigit{1}}{\isacharunderscore}{\kern0pt}sig{\isadigit{1}}}\ \isavar{{\isasymphi}}{\isacharsemicolon}{\kern0pt}\ \isaconst{id{\isadigit{1}}{\isacharunderscore}{\kern0pt}cl}\ {\isadigit{2}}\ \isavar{{\isasymphi}}{\isasymrbrakk}\ {\isasymLongrightarrow}\ {\isasymexists}\isabound{p}{\isachardot}{\kern0pt}\ {\isasymforall}\isabound{n}{\isasymge}\isabound{p}{\isachardot}{\kern0pt}\ {\isasymexists}\isabound{k}{\isacharless}{\kern0pt}\isaconst{b{\isadigit{8}}{\isadigit{7}}c{\isacharunderscore}{\kern0pt}H}\ {\isacharparenleft}{\kern0pt}\isaconst{b{\isadigit{8}}{\isadigit{7}}c{\isacharunderscore}{\kern0pt}c}\ {\isadigit{1}}\ \isabound{n}{\isacharparenright}{\kern0pt}\ {\isadigit{1}}{\isachardot}{\kern0pt}\ \isaconst{id{\isadigit{1}}{\isacharunderscore}{\kern0pt}true}\ {\isacharparenleft}{\kern0pt}\isaconst{id{\isadigit{1}}{\isacharunderscore}{\kern0pt}inst}\ {\isacharparenleft}{\kern0pt}\isaconst{id{\isadigit{1}}{\isacharunderscore}{\kern0pt}inst}\ \isavar{{\isasymphi}}\ \isabound{k}{\isacharparenright}{\kern0pt}\ \isabound{n}{\isacharparenright}{\kern0pt}}%
}%
\SNIP{SIGA-Paper-Statements:thm:id1i-l49a-0}{%
\isakeywordONE{thm}\isamarkupfalse%
\ id{\isadigit{1}}i{\isacharunderscore}{\kern0pt}l{\isadigit{4}}{\isadigit{9}}a%
\isanewline%
}%
\SNIP{SIGA-Paper-Statements:thm:id1i-l49a-1}{%
\isa{\isaconst{id{\isadigit{1}}g{\isacharunderscore}{\kern0pt}ll}\ {\isadigit{1}}\ {\isacharparenleft}{\kern0pt}\isaconst{id{\isadigit{1}}i{\isacharunderscore}{\kern0pt}kb}\ \isavar{k}{\isacharparenright}{\kern0pt}\ {\isacharparenleft}{\kern0pt}\isaconst{id{\isadigit{1}}i{\isacharunderscore}{\kern0pt}kb}\ {\isacharparenleft}{\kern0pt}\isaconst{Suc}\ \isavar{k}{\isacharparenright}{\kern0pt}{\isacharparenright}{\kern0pt}}%
}%
\SNIP{SIGA-Paper-Statements:thm:id1i-l49b-0}{%
\isakeywordONE{thm}\isamarkupfalse%
\ id{\isadigit{1}}i{\isacharunderscore}{\kern0pt}l{\isadigit{4}}{\isadigit{9}}b%
\isanewline%
}%
\SNIP{SIGA-Paper-Statements:thm:id1i-l49b-1}{%
\isa{\isaconst{id{\isadigit{1}}i{\isacharunderscore}{\kern0pt}arr}\ {\isadigit{6}}\ {\isacharparenleft}{\kern0pt}\isaconst{id{\isadigit{1}}i{\isacharunderscore}{\kern0pt}kb}\ \isavar{k}{\isacharparenright}{\kern0pt}\ {\isacharparenleft}{\kern0pt}\isaconst{id{\isadigit{1}}i{\isacharunderscore}{\kern0pt}kb}\ {\isacharparenleft}{\kern0pt}\isaconst{Suc}\ \isavar{k}{\isacharparenright}{\kern0pt}{\isacharparenright}{\kern0pt}}%
}%
\SNIP{SIGA-Paper-Statements:thm:id1i-l410-0}{%
\isakeywordONE{thm}\isamarkupfalse%
\ id{\isadigit{1}}i{\isacharunderscore}{\kern0pt}l{\isadigit{4}}{\isadigit{1}}{\isadigit{0}}%
\isanewline%
}%
\SNIP{SIGA-Paper-Statements:thm:id1i-l410-1}{%
\isa{\isaconst{id{\isadigit{1}}{\isacharunderscore}{\kern0pt}sent}\ \isavar{A}\ {\isasymLongrightarrow}\ \isaconst{id{\isadigit{1}}i{\isacharunderscore}{\kern0pt}D}\ {\isacharparenleft}{\kern0pt}\isaconst{id{\isadigit{1}}i{\isacharunderscore}{\kern0pt}kb}\ {\isacharparenleft}{\kern0pt}\isaconst{id{\isadigit{1}}{\isacharunderscore}{\kern0pt}len}\ \isavar{A}{\isacharparenright}{\kern0pt}{\isacharparenright}{\kern0pt}\ {\isadigit{0}}\ {\isacharbraceleft}{\kern0pt}{\isacharbar}{\kern0pt}\isaconst{id{\isadigit{1}}{\isacharunderscore}{\kern0pt}neg}\ \isavar{A}{\isacharcomma}{\kern0pt}\ \isavar{A}{\isacharbar}{\kern0pt}{\isacharbraceright}{\kern0pt}}%
}%
\SNIP{SIGA-Paper-Statements:thm:id1i-l411-0}{%
\isakeywordONE{thm}\isamarkupfalse%
\ id{\isadigit{1}}i{\isacharunderscore}{\kern0pt}l{\isadigit{4}}{\isadigit{1}}{\isadigit{1}}%
\isanewline%
}%
\SNIP{SIGA-Paper-Statements:thm:id1i-l411-1}{%
\isa{\isaconst{id{\isadigit{1}}{\isacharunderscore}{\kern0pt}cl}\ {\isadigit{1}}\ \isavar{F}\ {\isasymLongrightarrow}\ \isaconst{id{\isadigit{1}}i{\isacharunderscore}{\kern0pt}D}\ {\isacharparenleft}{\kern0pt}\isaconst{id{\isadigit{1}}g{\isacharunderscore}{\kern0pt}add}\ {\isacharparenleft}{\kern0pt}\isaconst{id{\isadigit{1}}i{\isacharunderscore}{\kern0pt}kb}\ {\isacharparenleft}{\kern0pt}\isaconst{id{\isadigit{1}}{\isacharunderscore}{\kern0pt}len}\ \isavar{F}{\isacharparenright}{\kern0pt}{\isacharparenright}{\kern0pt}\ {\isacharparenleft}{\kern0pt}\isaconst{OP}\ {\isadigit{0}}\ \isaconst{ot{\isacharunderscore}{\kern0pt}one}\ \isaconst{OZ}{\isacharparenright}{\kern0pt}{\isacharparenright}{\kern0pt}\ {\isadigit{0}}\ {\isacharbraceleft}{\kern0pt}{\isacharbar}{\kern0pt}\isaconst{id{\isadigit{1}}{\isacharunderscore}{\kern0pt}neg}\ {\isacharparenleft}{\kern0pt}\isaconst{id{\isadigit{1}}{\isacharunderscore}{\kern0pt}app}\ \isavar{F}\ {\isacharparenleft}{\kern0pt}\isaconst{id{\isadigit{1}}{\isacharunderscore}{\kern0pt}num}\ {\isadigit{0}}{\isacharparenright}{\kern0pt}{\isacharparenright}{\kern0pt}{\isacharcomma}{\kern0pt}\ \isaconst{id{\isadigit{1}}{\isacharunderscore}{\kern0pt}neg}\ {\isacharparenleft}{\kern0pt}\isaconst{id{\isadigit{1}}i{\isacharunderscore}{\kern0pt}Gs}\ \isavar{F}{\isacharparenright}{\kern0pt}{\isacharcomma}{\kern0pt}\ \isaconst{FNNat}\ {\isacharparenleft}{\kern0pt}\isaconst{id{\isadigit{1}}{\isacharunderscore}{\kern0pt}num}\ \isavar{n}{\isacharparenright}{\kern0pt}{\isacharcomma}{\kern0pt}\ \isaconst{id{\isadigit{1}}{\isacharunderscore}{\kern0pt}app}\ \isavar{F}\ {\isacharparenleft}{\kern0pt}\isaconst{id{\isadigit{1}}{\isacharunderscore}{\kern0pt}num}\ \isavar{n}{\isacharparenright}{\kern0pt}{\isacharbar}{\kern0pt}{\isacharbraceright}{\kern0pt}}%
}%
\SNIP{SIGA-Paper-Statements:thm:id1i-l411-1-0}{%
\isakeywordONE{thm}\isamarkupfalse%
\ id{\isadigit{1}}i{\isacharunderscore}{\kern0pt}l{\isadigit{4}}{\isadigit{1}}{\isadigit{1}}{\isacharunderscore}{\kern0pt}{\isadigit{1}}%
\isanewline%
}%
\SNIP{SIGA-Paper-Statements:thm:id1i-l411-1-1}{%
\isa{\isaconst{id{\isadigit{1}}{\isacharunderscore}{\kern0pt}cl}\ {\isadigit{1}}\ \isavar{F}\ {\isasymLongrightarrow}\ \isaconst{id{\isadigit{1}}i{\isacharunderscore}{\kern0pt}D}\ {\isacharparenleft}{\kern0pt}\isaconst{id{\isadigit{1}}g{\isacharunderscore}{\kern0pt}add}\ {\isacharparenleft}{\kern0pt}\isaconst{id{\isadigit{1}}i{\isacharunderscore}{\kern0pt}kb}\ {\isacharparenleft}{\kern0pt}\isaconst{id{\isadigit{1}}{\isacharunderscore}{\kern0pt}len}\ \isavar{F}{\isacharparenright}{\kern0pt}{\isacharparenright}{\kern0pt}\ {\isacharparenleft}{\kern0pt}\isaconst{b{\isadigit{8}}{\isadigit{7}}{\isacharunderscore}{\kern0pt}num}\ {\isacharparenleft}{\kern0pt}{\isadigit{3}}\ {\isacharasterisk}{\kern0pt}\ \isavar{n}{\isacharparenright}{\kern0pt}{\isacharparenright}{\kern0pt}{\isacharparenright}{\kern0pt}\ {\isadigit{0}}\ {\isacharbraceleft}{\kern0pt}{\isacharbar}{\kern0pt}\isaconst{id{\isadigit{1}}{\isacharunderscore}{\kern0pt}neg}\ {\isacharparenleft}{\kern0pt}\isaconst{id{\isadigit{1}}{\isacharunderscore}{\kern0pt}app}\ \isavar{F}\ {\isacharparenleft}{\kern0pt}\isaconst{id{\isadigit{1}}{\isacharunderscore}{\kern0pt}num}\ {\isadigit{0}}{\isacharparenright}{\kern0pt}{\isacharparenright}{\kern0pt}{\isacharcomma}{\kern0pt}\ \isaconst{id{\isadigit{1}}{\isacharunderscore}{\kern0pt}neg}\ {\isacharparenleft}{\kern0pt}\isaconst{id{\isadigit{1}}i{\isacharunderscore}{\kern0pt}Gs}\ \isavar{F}{\isacharparenright}{\kern0pt}{\isacharcomma}{\kern0pt}\ \isaconst{id{\isadigit{1}}{\isacharunderscore}{\kern0pt}app}\ \isavar{F}\ {\isacharparenleft}{\kern0pt}\isaconst{id{\isadigit{1}}{\isacharunderscore}{\kern0pt}num}\ \isavar{n}{\isacharparenright}{\kern0pt}{\isacharbar}{\kern0pt}{\isacharbraceright}{\kern0pt}}%
}%
\SNIP{SIGA-Paper-Statements:thm:id1i-l412-0}{%
\isakeywordONE{thm}\isamarkupfalse%
\ id{\isadigit{1}}i{\isacharunderscore}{\kern0pt}l{\isadigit{4}}{\isadigit{1}}{\isadigit{2}}%
\isanewline%
}%
\SNIP{SIGA-Paper-Statements:thm:id1i-l412-1}{%
\isa{{\isasymlbrakk}\isaconst{id{\isadigit{1}}i{\isacharunderscore}{\kern0pt}D}\ \isavar{a}\ {\isadigit{1}}\ {\isacharparenleft}{\kern0pt}\isaconst{FP}\ \isavar{A}\ {\isacharparenleft}{\kern0pt}\isaconst{id{\isadigit{1}}{\isacharunderscore}{\kern0pt}num}\ \isavar{n}{\isacharparenright}{\kern0pt}\ {\isasymtriangleright}\ \isavar{{\isasymDelta}}{\isacharparenright}{\kern0pt}{\isacharsemicolon}{\kern0pt}\ \isaconst{ot{\isacharunderscore}{\kern0pt}T}\ {\isadigit{0}}\ \isavar{a}{\isacharsemicolon}{\kern0pt}\ {\isasymforall}\isabound{B}{\isacharbar}{\kern0pt}{\isasymin}{\isacharbar}{\kern0pt}\isavar{{\isasymDelta}}{\isachardot}{\kern0pt}\ \isaconst{id{\isadigit{1}}{\isacharunderscore}{\kern0pt}pos{\isadigit{0}}}\ \isabound{B}{\isacharsemicolon}{\kern0pt}\ \isaconst{id{\isadigit{1}}{\isacharunderscore}{\kern0pt}cl}\ {\isadigit{1}}\ \isavar{F}{\isasymrbrakk}\ {\isasymLongrightarrow}\ \isaconst{id{\isadigit{1}}i{\isacharunderscore}{\kern0pt}D}\ {\isacharparenleft}{\kern0pt}\isaconst{id{\isadigit{1}}g{\isacharunderscore}{\kern0pt}add}\ {\isacharparenleft}{\kern0pt}\isaconst{id{\isadigit{1}}i{\isacharunderscore}{\kern0pt}kb}\ {\isacharparenleft}{\kern0pt}\isaconst{id{\isadigit{1}}{\isacharunderscore}{\kern0pt}len}\ \isavar{F}{\isacharparenright}{\kern0pt}{\isacharparenright}{\kern0pt}\ \isavar{a}{\isacharparenright}{\kern0pt}\ {\isadigit{1}}\ {\isacharparenleft}{\kern0pt}\isaconst{id{\isadigit{1}}{\isacharunderscore}{\kern0pt}neg}\ {\isacharparenleft}{\kern0pt}\isaconst{id{\isadigit{1}}i{\isacharunderscore}{\kern0pt}G}\ \isavar{A}\ \isavar{F}{\isacharparenright}{\kern0pt}\ {\isasymtriangleright}\ \isaconst{id{\isadigit{1}}{\isacharunderscore}{\kern0pt}app}\ \isavar{F}\ {\isacharparenleft}{\kern0pt}\isaconst{id{\isadigit{1}}{\isacharunderscore}{\kern0pt}num}\ \isavar{n}{\isacharparenright}{\kern0pt}\ {\isasymtriangleright}\ \isavar{{\isasymDelta}}{\isacharparenright}{\kern0pt}}%
}%
\SNIP{SIGA-Paper-Statements:thm:id1i-l412-gen-0}{%
\isakeywordONE{thm}\isamarkupfalse%
\ id{\isadigit{1}}i{\isacharunderscore}{\kern0pt}l{\isadigit{4}}{\isadigit{1}}{\isadigit{2}}{\isacharunderscore}{\kern0pt}gen%
\isanewline%
}%
\SNIP{SIGA-Paper-Statements:thm:id1i-l412-gen-1}{%
\isa{{\isasymlbrakk}\isaconst{id{\isadigit{1}}i{\isacharunderscore}{\kern0pt}D{\isadigit{0}}}\ \isavar{a}\ \isavar{m}\ \isavar{{\isasymTheta}}{\isacharsemicolon}{\kern0pt}\ \isavar{m}\ {\isacharequal}{\kern0pt}\ {\isadigit{1}}{\isacharsemicolon}{\kern0pt}\ \isavar{{\isasymTheta}}\ {\isacharequal}{\kern0pt}\ \isavar{{\isasymGamma}{\isadigit{0}}{\isachardot}{\kern0pt}{\isadigit{0}}}\ {\isacharbar}{\kern0pt}{\isasymunion}{\isacharbar}{\kern0pt}\ \isavar{{\isasymGamma}}{\isacharsemicolon}{\kern0pt}\ {\isasymforall}\isabound{B}{\isacharbar}{\kern0pt}{\isasymin}{\isacharbar}{\kern0pt}\isavar{{\isasymTheta}}{\isachardot}{\kern0pt}\ \isaconst{id{\isadigit{1}}{\isacharunderscore}{\kern0pt}pos{\isadigit{0}}}\ \isabound{B}{\isacharsemicolon}{\kern0pt}\ \isaconst{id{\isadigit{1}}{\isacharunderscore}{\kern0pt}cl}\ {\isadigit{1}}\ \isavar{F}{\isasymrbrakk}\ {\isasymLongrightarrow}\ \isaconst{id{\isadigit{1}}i{\isacharunderscore}{\kern0pt}D}\ {\isacharparenleft}{\kern0pt}\isaconst{id{\isadigit{1}}g{\isacharunderscore}{\kern0pt}add}\ {\isacharparenleft}{\kern0pt}\isaconst{id{\isadigit{1}}i{\isacharunderscore}{\kern0pt}kb}\ {\isacharparenleft}{\kern0pt}\isaconst{id{\isadigit{1}}{\isacharunderscore}{\kern0pt}len}\ \isavar{F}{\isacharparenright}{\kern0pt}{\isacharparenright}{\kern0pt}\ \isavar{a}{\isacharparenright}{\kern0pt}\ {\isadigit{1}}\ {\isacharparenleft}{\kern0pt}\isavar{{\isasymGamma}{\isadigit{0}}{\isachardot}{\kern0pt}{\isadigit{0}}}\ {\isacharbar}{\kern0pt}{\isasymunion}{\isacharbar}{\kern0pt}\ {\isacharparenleft}{\kern0pt}\isaconst{id{\isadigit{1}}{\isacharunderscore}{\kern0pt}neg}\ {\isacharparenleft}{\kern0pt}\isaconst{id{\isadigit{1}}i{\isacharunderscore}{\kern0pt}G}\ \isavar{Aop}\ \isavar{F}{\isacharparenright}{\kern0pt}\ {\isasymtriangleright}\ \isaconst{id{\isadigit{1}}{\isacharunderscore}{\kern0pt}star}\ \isavar{Aop}\ \isavar{F}\ {\isacharbar}{\kern0pt}{\isacharbackquote}{\kern0pt}{\isacharbar}{\kern0pt}\ \isavar{{\isasymGamma}}{\isacharparenright}{\kern0pt}{\isacharparenright}{\kern0pt}}%
}%
\SNIP{SIGA-Paper-Statements:thm:id1i-l413-0}{%
\isakeywordONE{thm}\isamarkupfalse%
\ id{\isadigit{1}}i{\isacharunderscore}{\kern0pt}l{\isadigit{4}}{\isadigit{1}}{\isadigit{3}}%
\isanewline%
}%
\SNIP{SIGA-Paper-Statements:thm:id1i-l413-1}{%
\isa{\isaconst{id{\isadigit{1}}{\isacharunderscore}{\kern0pt}cl}\ {\isadigit{1}}\ \isavar{F}\ {\isasymLongrightarrow}\ \isaconst{id{\isadigit{1}}i{\isacharunderscore}{\kern0pt}D}\ {\isacharparenleft}{\kern0pt}\isaconst{id{\isadigit{1}}g{\isacharunderscore}{\kern0pt}add}\ {\isacharparenleft}{\kern0pt}\isaconst{id{\isadigit{1}}i{\isacharunderscore}{\kern0pt}kb}\ {\isacharparenleft}{\kern0pt}\isaconst{id{\isadigit{1}}{\isacharunderscore}{\kern0pt}len}\ \isavar{F}{\isacharparenright}{\kern0pt}{\isacharparenright}{\kern0pt}\ {\isacharparenleft}{\kern0pt}\isaconst{OP}\ {\isadigit{1}}\ \isaconst{OZ}\ \isaconst{OZ}{\isacharparenright}{\kern0pt}{\isacharparenright}{\kern0pt}\ {\isadigit{1}}\ {\isacharbraceleft}{\kern0pt}{\isacharbar}{\kern0pt}\isaconst{id{\isadigit{1}}{\isacharunderscore}{\kern0pt}neg}\ {\isacharparenleft}{\kern0pt}\isaconst{id{\isadigit{1}}i{\isacharunderscore}{\kern0pt}G}\ \isavar{A}\ \isavar{F}{\isacharparenright}{\kern0pt}{\isacharcomma}{\kern0pt}\ \isaconst{FNP}\ \isavar{A}\ {\isacharparenleft}{\kern0pt}\isaconst{id{\isadigit{1}}{\isacharunderscore}{\kern0pt}num}\ \isavar{n}{\isacharparenright}{\kern0pt}{\isacharcomma}{\kern0pt}\ \isaconst{id{\isadigit{1}}{\isacharunderscore}{\kern0pt}inst}\ \isavar{F}\ \isavar{n}{\isacharbar}{\kern0pt}{\isacharbraceright}{\kern0pt}}%
}%
\SNIP{SIGA-Paper-Statements:thm:id1i-Om-dom-0}{%
\isakeywordONE{thm}\isamarkupfalse%
\ id{\isadigit{1}}i{\isacharunderscore}{\kern0pt}Om{\isacharunderscore}{\kern0pt}dom%
\isanewline%
}%
\SNIP{SIGA-Paper-Statements:thm:id1i-Om-dom-1}{%
\isa{\isaconst{b{\isadigit{8}}{\isadigit{7}}{\isacharunderscore}{\kern0pt}dom}\ {\isacharparenleft}{\kern0pt}\isaconst{id{\isadigit{1}}g{\isacharunderscore}{\kern0pt}add}\ \isavar{a}\ {\isacharparenleft}{\kern0pt}\isaconst{OP}\ {\isadigit{1}}\ \isaconst{OZ}\ \isaconst{OZ}{\isacharparenright}{\kern0pt}{\isacharparenright}{\kern0pt}\ {\isacharequal}{\kern0pt}\ \isaconst{DT}\ {\isadigit{0}}}%
}%
\SNIP{SIGA-Paper-Statements:thm:id1i-Om-fs-0}{%
\isakeywordONE{thm}\isamarkupfalse%
\ id{\isadigit{1}}i{\isacharunderscore}{\kern0pt}Om{\isacharunderscore}{\kern0pt}fs%
\isanewline%
}%
\SNIP{SIGA-Paper-Statements:thm:id1i-Om-fs-1}{%
\isa{\isaconst{b{\isadigit{8}}{\isadigit{7}}{\isacharunderscore}{\kern0pt}fs}\ {\isacharparenleft}{\kern0pt}\isaconst{id{\isadigit{1}}g{\isacharunderscore}{\kern0pt}add}\ \isavar{a}\ {\isacharparenleft}{\kern0pt}\isaconst{OP}\ {\isadigit{1}}\ \isaconst{OZ}\ \isaconst{OZ}{\isacharparenright}{\kern0pt}{\isacharparenright}{\kern0pt}\ \isavar{z}\ {\isacharequal}{\kern0pt}\ \isaconst{id{\isadigit{1}}g{\isacharunderscore}{\kern0pt}add}\ \isavar{a}\ \isavar{z}}%
}%
\SNIP{SIGA-Paper-Statements:thm:id1i-prop1-0}{%
\isakeywordONE{thm}\isamarkupfalse%
\ id{\isadigit{1}}i{\isacharunderscore}{\kern0pt}prop{\isadigit{1}}%
\isanewline%
}%
\SNIP{SIGA-Paper-Statements:thm:id1i-prop1-1}{%
\isa{\isaconst{id{\isadigit{1}}{\isacharunderscore}{\kern0pt}ax}\ \isavar{B}\ {\isasymLongrightarrow}\ \isaconst{id{\isadigit{1}}i{\isacharunderscore}{\kern0pt}D}\ {\isacharparenleft}{\kern0pt}\isaconst{id{\isadigit{1}}i{\isacharunderscore}{\kern0pt}kb}\ {\isacharparenleft}{\kern0pt}\isaconst{id{\isadigit{1}}{\isacharunderscore}{\kern0pt}len}\ {\isacharparenleft}{\kern0pt}\isaconst{id{\isadigit{1}}{\isacharunderscore}{\kern0pt}rN}\ \isavar{B}{\isacharparenright}{\kern0pt}\ {\isacharplus}{\kern0pt}\ {\isadigit{4}}{\isacharparenright}{\kern0pt}{\isacharparenright}{\kern0pt}\ {\isadigit{1}}\ {\isacharbraceleft}{\kern0pt}{\isacharbar}{\kern0pt}\isaconst{id{\isadigit{1}}{\isacharunderscore}{\kern0pt}rN}\ \isavar{B}{\isacharbar}{\kern0pt}{\isacharbraceright}{\kern0pt}}%
}%
\SNIP{SIGA-Paper-Statements:thm:id1i-ax-qfR-0}{%
\isakeywordONE{thm}\isamarkupfalse%
\ id{\isadigit{1}}i{\isacharunderscore}{\kern0pt}ax{\isacharunderscore}{\kern0pt}qfR%
\isanewline%
}%
\SNIP{SIGA-Paper-Statements:thm:id1i-ax-qfR-1}{%
\isa{{\isasymlbrakk}\isaconst{id{\isadigit{1}}{\isacharunderscore}{\kern0pt}qfR}\ \isavar{B}{\isacharsemicolon}{\kern0pt}\ \isaconst{id{\isadigit{1}}{\isacharunderscore}{\kern0pt}sent}\ \isavar{B}{\isacharsemicolon}{\kern0pt}\ \isaconst{id{\isadigit{1}}{\isacharunderscore}{\kern0pt}true}\ \isavar{B}{\isacharsemicolon}{\kern0pt}\ \isavar{B}\ {\isacharbar}{\kern0pt}{\isasymin}{\isacharbar}{\kern0pt}\ \isavar{{\isasymTheta}}{\isasymrbrakk}\ {\isasymLongrightarrow}\ \isaconst{id{\isadigit{1}}i{\isacharunderscore}{\kern0pt}D}\ {\isacharparenleft}{\kern0pt}\isaconst{id{\isadigit{1}}i{\isacharunderscore}{\kern0pt}kb}\ {\isacharparenleft}{\kern0pt}\isaconst{id{\isadigit{1}}{\isacharunderscore}{\kern0pt}len}\ \isavar{B}{\isacharparenright}{\kern0pt}{\isacharparenright}{\kern0pt}\ \isavar{m}\ \isavar{{\isasymTheta}}}%
}%
\SNIP{SIGA-Paper-Statements:thm:id1i-ax-ind-0}{%
\isakeywordONE{thm}\isamarkupfalse%
\ id{\isadigit{1}}i{\isacharunderscore}{\kern0pt}ax{\isacharunderscore}{\kern0pt}ind%
\isanewline%
}%
\SNIP{SIGA-Paper-Statements:thm:id1i-ax-ind-1}{%
\isa{\isaconst{id{\isadigit{1}}{\isacharunderscore}{\kern0pt}cl}\ {\isadigit{1}}\ \isavar{F}\ {\isasymLongrightarrow}\ \isaconst{id{\isadigit{1}}i{\isacharunderscore}{\kern0pt}D}\ {\isacharparenleft}{\kern0pt}\isaconst{id{\isadigit{1}}i{\isacharunderscore}{\kern0pt}kb}\ {\isacharparenleft}{\kern0pt}\isaconst{id{\isadigit{1}}{\isacharunderscore}{\kern0pt}len}\ {\isacharparenleft}{\kern0pt}\isaconst{id{\isadigit{1}}{\isacharunderscore}{\kern0pt}rN}\ \isavar{F}{\isacharparenright}{\kern0pt}\ {\isacharplus}{\kern0pt}\ {\isadigit{8}}{\isacharparenright}{\kern0pt}{\isacharparenright}{\kern0pt}\ \isavar{m}\ {\isacharbraceleft}{\kern0pt}{\isacharbar}{\kern0pt}\isaconst{id{\isadigit{1}}{\isacharunderscore}{\kern0pt}rN}\ {\isacharparenleft}{\kern0pt}\isaconst{id{\isadigit{1}}{\isacharunderscore}{\kern0pt}indf}\ \isavar{F}{\isacharparenright}{\kern0pt}{\isacharbar}{\kern0pt}{\isacharbraceright}{\kern0pt}}%
}%
\SNIP{SIGA-Paper-Statements:thm:id1i-ax-p1-0}{%
\isakeywordONE{thm}\isamarkupfalse%
\ id{\isadigit{1}}i{\isacharunderscore}{\kern0pt}ax{\isacharunderscore}{\kern0pt}p{\isadigit{1}}%
\isanewline%
}%
\SNIP{SIGA-Paper-Statements:thm:id1i-ax-p1-1}{%
\isa{\isaconst{id{\isadigit{1}}{\isacharunderscore}{\kern0pt}opwf}\ \isavar{A}\ {\isasymLongrightarrow}\ \isaconst{id{\isadigit{1}}i{\isacharunderscore}{\kern0pt}D}\ {\isacharparenleft}{\kern0pt}\isaconst{id{\isadigit{1}}i{\isacharunderscore}{\kern0pt}kb}\ {\isacharparenleft}{\kern0pt}\isaconst{id{\isadigit{1}}{\isacharunderscore}{\kern0pt}len}\ {\isacharparenleft}{\kern0pt}\isaconst{id{\isadigit{1}}{\isacharunderscore}{\kern0pt}rN}\ {\isacharparenleft}{\kern0pt}\isaconst{id{\isadigit{1}}{\isacharunderscore}{\kern0pt}opP}\ \isavar{A}{\isacharparenright}{\kern0pt}{\isacharparenright}{\kern0pt}\ {\isacharplus}{\kern0pt}\ {\isadigit{7}}{\isacharparenright}{\kern0pt}{\isacharparenright}{\kern0pt}\ \isavar{m}\ {\isacharbraceleft}{\kern0pt}{\isacharbar}{\kern0pt}\isaconst{id{\isadigit{1}}{\isacharunderscore}{\kern0pt}rN}\ {\isacharparenleft}{\kern0pt}\isaconst{id{\isadigit{1}}{\isacharunderscore}{\kern0pt}p{\isadigit{1}}f}\ \isavar{A}{\isacharparenright}{\kern0pt}{\isacharbar}{\kern0pt}{\isacharbraceright}{\kern0pt}}%
}%
\SNIP{SIGA-Paper-Statements:thm:id1i-ax-p2-0}{%
\isakeywordONE{thm}\isamarkupfalse%
\ id{\isadigit{1}}i{\isacharunderscore}{\kern0pt}ax{\isacharunderscore}{\kern0pt}p{\isadigit{2}}%
\isanewline%
}%
\SNIP{SIGA-Paper-Statements:thm:id1i-ax-p2-1}{%
\isa{\isaconst{id{\isadigit{1}}{\isacharunderscore}{\kern0pt}cl}\ {\isadigit{1}}\ \isavar{F}\ {\isasymLongrightarrow}\ \isaconst{id{\isadigit{1}}i{\isacharunderscore}{\kern0pt}D}\ {\isacharparenleft}{\kern0pt}\isaconst{id{\isadigit{1}}i{\isacharunderscore}{\kern0pt}kb}\ {\isacharparenleft}{\kern0pt}\isaconst{id{\isadigit{1}}{\isacharunderscore}{\kern0pt}len}\ {\isacharparenleft}{\kern0pt}\isaconst{id{\isadigit{1}}{\isacharunderscore}{\kern0pt}rN}\ \isavar{F}{\isacharparenright}{\kern0pt}\ {\isacharplus}{\kern0pt}\ {\isadigit{7}}{\isacharparenright}{\kern0pt}{\isacharparenright}{\kern0pt}\ {\isadigit{1}}\ {\isacharbraceleft}{\kern0pt}{\isacharbar}{\kern0pt}\isaconst{id{\isadigit{1}}{\isacharunderscore}{\kern0pt}rN}\ {\isacharparenleft}{\kern0pt}\isaconst{id{\isadigit{1}}{\isacharunderscore}{\kern0pt}p{\isadigit{2}}f}\ \isavar{A}\ \isavar{F}{\isacharparenright}{\kern0pt}{\isacharbar}{\kern0pt}{\isacharbraceright}{\kern0pt}}%
}%
\SNIP{SIGA-Paper-Statements:thm:id1i-ax-leib-0}{%
\isakeywordONE{thm}\isamarkupfalse%
\ id{\isadigit{1}}i{\isacharunderscore}{\kern0pt}ax{\isacharunderscore}{\kern0pt}leib%
\isanewline%
}%
\SNIP{SIGA-Paper-Statements:thm:id1i-ax-leib-1}{%
\isa{\isaconst{id{\isadigit{1}}i{\isacharunderscore}{\kern0pt}D}\ {\isacharparenleft}{\kern0pt}\isaconst{id{\isadigit{1}}i{\isacharunderscore}{\kern0pt}kb}\ {\isadigit{7}}{\isacharparenright}{\kern0pt}\ \isavar{m}\ {\isacharbraceleft}{\kern0pt}{\isacharbar}{\kern0pt}\isaconst{id{\isadigit{1}}{\isacharunderscore}{\kern0pt}rN}\ {\isacharparenleft}{\kern0pt}\isaconst{id{\isadigit{1}}{\isacharunderscore}{\kern0pt}leibf}\ \isavar{A}{\isacharparenright}{\kern0pt}{\isacharbar}{\kern0pt}{\isacharbraceright}{\kern0pt}}%
}%
\SNIP{SIGA-Paper-Statements:thm:id1i-prop2-0}{%
\isakeywordONE{thm}\isamarkupfalse%
\ id{\isadigit{1}}i{\isacharunderscore}{\kern0pt}prop{\isadigit{2}}%
\isanewline%
}%
\SNIP{SIGA-Paper-Statements:thm:id1i-prop2-1}{%
\isa{\isaconst{id{\isadigit{1}}{\isacharunderscore}{\kern0pt}pl{\isadigit{1}}}\ \isavar{d}\ \isavar{{\isasymGamma}}\ {\isasymLongrightarrow}\ {\isasymexists}\isabound{k}\ \isabound{M}{\isachardot}{\kern0pt}\ {\isasymforall}\isabound{{\isasymsigma}}{\isachardot}{\kern0pt}\ \isaconst{id{\isadigit{1}}i{\isacharunderscore}{\kern0pt}D}\ {\isacharparenleft}{\kern0pt}\isaconst{id{\isadigit{1}}i{\isacharunderscore}{\kern0pt}kb}\ \isabound{k}{\isacharparenright}{\kern0pt}\ \isabound{M}\ {\isacharparenleft}{\kern0pt}\isaconst{id{\isadigit{1}}i{\isacharunderscore}{\kern0pt}Nd}\ \isavar{d}\ \isabound{{\isasymsigma}}\ {\isacharbar}{\kern0pt}{\isasymunion}{\isacharbar}{\kern0pt}\ {\isacharparenleft}{\kern0pt}{\isasymlambda}\isabound{A}{\isachardot}{\kern0pt}\ \isaconst{id{\isadigit{1}}{\isacharunderscore}{\kern0pt}rN}\ {\isacharparenleft}{\kern0pt}\isaconst{id{\isadigit{1}}{\isacharunderscore}{\kern0pt}cls}\ \isabound{{\isasymsigma}}\ \isabound{A}{\isacharparenright}{\kern0pt}{\isacharparenright}{\kern0pt}\ {\isacharbar}{\kern0pt}{\isacharbackquote}{\kern0pt}{\isacharbar}{\kern0pt}\ \isavar{{\isasymGamma}}{\isacharparenright}{\kern0pt}}%
}%
\SNIP{SIGA-Paper-Statements:thm:id1i-prop2-0-0}{%
\isakeywordONE{thm}\isamarkupfalse%
\ id{\isadigit{1}}i{\isacharunderscore}{\kern0pt}prop{\isadigit{2}}{\isacharunderscore}{\kern0pt}{\isadigit{0}}%
\isanewline%
}%
\SNIP{SIGA-Paper-Statements:thm:id1i-prop2-0-1}{%
\isa{{\isasymlbrakk}\isaconst{id{\isadigit{1}}{\isacharunderscore}{\kern0pt}pl{\isadigit{1}}}\ {\isadigit{0}}\ \isavar{{\isasymGamma}}{\isacharsemicolon}{\kern0pt}\ \isaconst{fBall}\ \isavar{{\isasymGamma}}\ \isaconst{id{\isadigit{1}}{\isacharunderscore}{\kern0pt}sent}{\isasymrbrakk}\ {\isasymLongrightarrow}\ {\isasymexists}\isabound{k}\ \isabound{M}{\isachardot}{\kern0pt}\ \isaconst{id{\isadigit{1}}i{\isacharunderscore}{\kern0pt}D}\ {\isacharparenleft}{\kern0pt}\isaconst{id{\isadigit{1}}i{\isacharunderscore}{\kern0pt}kb}\ \isabound{k}{\isacharparenright}{\kern0pt}\ \isabound{M}\ {\isacharparenleft}{\kern0pt}\isaconst{id{\isadigit{1}}{\isacharunderscore}{\kern0pt}rN}\ {\isacharbar}{\kern0pt}{\isacharbackquote}{\kern0pt}{\isacharbar}{\kern0pt}\ \isavar{{\isasymGamma}}{\isacharparenright}{\kern0pt}}%
}%
\SNIP{SIGA-Paper-Statements:thm:id1i-l414-0}{%
\isakeywordONE{thm}\isamarkupfalse%
\ id{\isadigit{1}}i{\isacharunderscore}{\kern0pt}l{\isadigit{4}}{\isadigit{1}}{\isadigit{4}}%
\isanewline%
}%
\SNIP{SIGA-Paper-Statements:thm:id1i-l414-1}{%
\isa{\isaconst{id{\isadigit{1}}{\isacharunderscore}{\kern0pt}prv}\ \isavar{A}\ {\isasymLongrightarrow}\ {\isasymexists}\isabound{k}{\isachardot}{\kern0pt}\ \isaconst{id{\isadigit{1}}i{\isacharunderscore}{\kern0pt}D}\ {\isacharparenleft}{\kern0pt}\isaconst{id{\isadigit{1}}i{\isacharunderscore}{\kern0pt}kb}\ \isabound{k}{\isacharparenright}{\kern0pt}\ \isabound{k}\ {\isacharbraceleft}{\kern0pt}{\isacharbar}{\kern0pt}\isaconst{id{\isadigit{1}}{\isacharunderscore}{\kern0pt}rN}\ \isavar{A}{\isacharbar}{\kern0pt}{\isacharbraceright}{\kern0pt}}%
}%
\SNIP{SIGA-Paper-Statements:thm:id1i-l414-1-0}{%
\isakeywordONE{thm}\isamarkupfalse%
\ id{\isadigit{1}}i{\isacharunderscore}{\kern0pt}l{\isadigit{4}}{\isadigit{1}}{\isadigit{4}}{\isacharunderscore}{\kern0pt}{\isadigit{1}}%
\isanewline%
}%
\SNIP{SIGA-Paper-Statements:thm:id1i-l414-1-1}{%
\isa{\isaconst{id{\isadigit{1}}{\isacharunderscore}{\kern0pt}prv}\ \isavar{A}\ {\isasymLongrightarrow}\ {\isasymexists}\isabound{j}{\isachardot}{\kern0pt}\ \isabound{j}\ {\isasymnoteq}\ {\isadigit{0}}\ {\isasymand}\ \isaconst{id{\isadigit{1}}i{\isacharunderscore}{\kern0pt}D}\ {\isacharparenleft}{\kern0pt}\isaconst{b{\isadigit{8}}{\isadigit{7}}c{\isacharunderscore}{\kern0pt}D}\ {\isadigit{1}}\ \isabound{j}\ \isaconst{OZ}{\isacharparenright}{\kern0pt}\ {\isadigit{1}}\ {\isacharbraceleft}{\kern0pt}{\isacharbar}{\kern0pt}\isaconst{id{\isadigit{1}}{\isacharunderscore}{\kern0pt}rN}\ \isavar{A}{\isacharbar}{\kern0pt}{\isacharbraceright}{\kern0pt}}%
}%
\SNIP{SIGA-Paper-Statements:thm:id1i-cuts-0}{%
\isakeywordONE{thm}\isamarkupfalse%
\ id{\isadigit{1}}i{\isacharunderscore}{\kern0pt}cuts%
\isanewline%
}%
\SNIP{SIGA-Paper-Statements:thm:id1i-cuts-1}{%
\isa{{\isasymlbrakk}{\isasymforall}\isabound{B}{\isasymin}\isaconst{set}\ \isavar{As}{\isachardot}{\kern0pt}\ \isaconst{id{\isadigit{1}}{\isacharunderscore}{\kern0pt}ax}\ \isabound{B}{\isacharsemicolon}{\kern0pt}\ \isaconst{id{\isadigit{1}}i{\isacharunderscore}{\kern0pt}D}\ {\isacharparenleft}{\kern0pt}\isaconst{id{\isadigit{1}}i{\isacharunderscore}{\kern0pt}kb}\ \isavar{k}{\isacharparenright}{\kern0pt}\ \isavar{M}\ {\isacharparenleft}{\kern0pt}\isavar{{\isasymDelta}}\ {\isacharbar}{\kern0pt}{\isasymunion}{\isacharbar}{\kern0pt}\ \isaconst{fset{\isacharunderscore}{\kern0pt}of{\isacharunderscore}{\kern0pt}list}\ {\isacharparenleft}{\kern0pt}\isaconst{map}\ {\isacharparenleft}{\kern0pt}{\isasymlambda}\isabound{B}{\isachardot}{\kern0pt}\ \isaconst{id{\isadigit{1}}{\isacharunderscore}{\kern0pt}neg}\ {\isacharparenleft}{\kern0pt}\isaconst{id{\isadigit{1}}{\isacharunderscore}{\kern0pt}rN}\ \isabound{B}{\isacharparenright}{\kern0pt}{\isacharparenright}{\kern0pt}\ \isavar{As}{\isacharparenright}{\kern0pt}{\isacharparenright}{\kern0pt}{\isasymrbrakk}\ {\isasymLongrightarrow}\ {\isasymexists}\isabound{k{\isacharprime}{\kern0pt}}\ \isabound{M{\isacharprime}{\kern0pt}}{\isachardot}{\kern0pt}\ \isaconst{id{\isadigit{1}}i{\isacharunderscore}{\kern0pt}D}\ {\isacharparenleft}{\kern0pt}\isaconst{id{\isadigit{1}}i{\isacharunderscore}{\kern0pt}kb}\ \isabound{k{\isacharprime}{\kern0pt}}{\isacharparenright}{\kern0pt}\ \isabound{M{\isacharprime}{\kern0pt}}\ \isavar{{\isasymDelta}}}%
}%
\SNIP{SIGA-Paper-Statements:thm:id1-B87-shift-pl1-0}{%
\isakeywordONE{thm}\isamarkupfalse%
\ id{\isadigit{1}}{\isacharunderscore}{\kern0pt}B{\isadigit{8}}{\isadigit{7}}{\isacharunderscore}{\kern0pt}shift{\isacharunderscore}{\kern0pt}pl{\isadigit{1}}%
\isanewline%
}%
\SNIP{SIGA-Paper-Statements:thm:id1-B87-shift-pl1-1}{%
\isa{\isaconst{id{\isadigit{1}}{\isacharunderscore}{\kern0pt}pl{\isadigit{1}}}\ {\isadigit{0}}\ {\isacharbraceleft}{\kern0pt}{\isacharbar}{\kern0pt}\isaconst{id{\isadigit{1}}{\isacharunderscore}{\kern0pt}B{\isadigit{8}}{\isadigit{7}}T}{\isacharcomma}{\kern0pt}\ \isaconst{id{\isadigit{1}}{\isacharunderscore}{\kern0pt}neg}\ \isaconst{id{\isadigit{1}}{\isacharunderscore}{\kern0pt}B{\isadigit{8}}{\isadigit{7}}S}{\isacharcomma}{\kern0pt}\ \isaconst{id{\isadigit{1}}{\isacharunderscore}{\kern0pt}neg}\ \isaconst{id{\isadigit{1}}{\isacharunderscore}{\kern0pt}Refl}{\isacharbar}{\kern0pt}{\isacharbraceright}{\kern0pt}}%
}%
\SNIP{SIGA-Paper-Statements:thm:id1-ax-Refl-0}{%
\isakeywordONE{thm}\isamarkupfalse%
\ id{\isadigit{1}}{\isacharunderscore}{\kern0pt}ax{\isacharunderscore}{\kern0pt}Refl%
\isanewline%
}%
\SNIP{SIGA-Paper-Statements:thm:id1-ax-Refl-1}{%
\isa{\isaconst{id{\isadigit{1}}{\isacharunderscore}{\kern0pt}ax}\ \isaconst{id{\isadigit{1}}{\isacharunderscore}{\kern0pt}Refl}}%
}%
\SNIP{SIGA-Paper-Statements:thm:id1-prv-mp-0}{%
\isakeywordONE{thm}\isamarkupfalse%
\ id{\isadigit{1}}{\isacharunderscore}{\kern0pt}prv{\isacharunderscore}{\kern0pt}mp%
\isanewline%
}%
\SNIP{SIGA-Paper-Statements:thm:id1-prv-mp-1}{%
\isa{{\isasymlbrakk}\isaconst{id{\isadigit{1}}{\isacharunderscore}{\kern0pt}prv}\ \isavar{A}{\isacharsemicolon}{\kern0pt}\ \isaconst{id{\isadigit{1}}{\isacharunderscore}{\kern0pt}sent}\ \isavar{B}{\isacharsemicolon}{\kern0pt}\ {\isasymforall}\isabound{C}{\isasymin}\isaconst{set}\ \isavar{Cs}{\isachardot}{\kern0pt}\ \isaconst{id{\isadigit{1}}{\isacharunderscore}{\kern0pt}ax}\ \isabound{C}{\isacharsemicolon}{\kern0pt}\ \isaconst{id{\isadigit{1}}{\isacharunderscore}{\kern0pt}pl{\isadigit{1}}}\ {\isadigit{0}}\ {\isacharparenleft}{\kern0pt}\isavar{B}\ {\isasymtriangleright}\ \isaconst{id{\isadigit{1}}{\isacharunderscore}{\kern0pt}neg}\ \isavar{A}\ {\isasymtriangleright}\ \isaconst{fset{\isacharunderscore}{\kern0pt}of{\isacharunderscore}{\kern0pt}list}\ {\isacharparenleft}{\kern0pt}\isaconst{map}\ \isaconst{id{\isadigit{1}}{\isacharunderscore}{\kern0pt}neg}\ \isavar{Cs}{\isacharparenright}{\kern0pt}{\isacharparenright}{\kern0pt}{\isasymrbrakk}\ {\isasymLongrightarrow}\ \isaconst{id{\isadigit{1}}{\isacharunderscore}{\kern0pt}prv}\ \isavar{B}}%
}%
\SNIP{SIGA-Paper-Statements:thm:id1i-arr9-0}{%
\isakeywordONE{thm}\isamarkupfalse%
\ id{\isadigit{1}}i{\isacharunderscore}{\kern0pt}arr{\isadigit{9}}%
\isanewline%
}%
\SNIP{SIGA-Paper-Statements:thm:id1i-arr9-1}{%
\isa{\isaconst{id{\isadigit{1}}i{\isacharunderscore}{\kern0pt}arr}\ {\isadigit{9}}\ {\isacharparenleft}{\kern0pt}\isaconst{id{\isadigit{1}}g{\isacharunderscore}{\kern0pt}add}\ {\isacharparenleft}{\kern0pt}\isaconst{id{\isadigit{1}}i{\isacharunderscore}{\kern0pt}kb}\ \isavar{k}{\isacharparenright}{\kern0pt}\ {\isacharparenleft}{\kern0pt}\isaconst{id{\isadigit{1}}i{\isacharunderscore}{\kern0pt}kb}\ \isavar{k}{\isacharparenright}{\kern0pt}{\isacharparenright}{\kern0pt}\ {\isacharparenleft}{\kern0pt}\isaconst{id{\isadigit{1}}i{\isacharunderscore}{\kern0pt}kb}\ {\isacharparenleft}{\kern0pt}\isaconst{Suc}\ {\isacharparenleft}{\kern0pt}\isaconst{Suc}\ \isavar{k}{\isacharparenright}{\kern0pt}{\isacharparenright}{\kern0pt}{\isacharparenright}{\kern0pt}}%
}%
\SNIP{SIGA-Paper-Statements:thm:id1-star-N-0}{%
\isakeywordONE{thm}\isamarkupfalse%
\ id{\isadigit{1}}{\isacharunderscore}{\kern0pt}star{\isacharunderscore}{\kern0pt}N%
\isanewline%
}%
\SNIP{SIGA-Paper-Statements:thm:id1-star-N-1}{%
\isa{\isaconst{id{\isadigit{1}}{\isacharunderscore}{\kern0pt}qf}\ \isavar{F}\ {\isasymLongrightarrow}\ \isaconst{id{\isadigit{1}}{\isacharunderscore}{\kern0pt}star}\ \isavar{A}\ \isavar{F}\ {\isacharparenleft}{\kern0pt}\isaconst{id{\isadigit{1}}{\isacharunderscore}{\kern0pt}rN}\ \isavar{C}{\isacharparenright}{\kern0pt}\ {\isacharequal}{\kern0pt}\ \isaconst{id{\isadigit{1}}{\isacharunderscore}{\kern0pt}rN}\ {\isacharparenleft}{\kern0pt}\isaconst{id{\isadigit{1}}{\isacharunderscore}{\kern0pt}star}\ \isavar{A}\ \isavar{F}\ \isavar{C}{\isacharparenright}{\kern0pt}}%
}%
\SNIP{SIGA-Paper-Statements:thm:id1-star-N-cex-0}{%
\isakeywordONE{thm}\isamarkupfalse%
\ id{\isadigit{1}}{\isacharunderscore}{\kern0pt}star{\isacharunderscore}{\kern0pt}N{\isacharunderscore}{\kern0pt}cex%
\isanewline%
}%
\SNIP{SIGA-Paper-Statements:thm:id1-star-N-cex-1}{%
\isa{\isaconst{id{\isadigit{1}}{\isacharunderscore}{\kern0pt}star}\ \isavar{A}\ {\isacharparenleft}{\kern0pt}\isaconst{FAll}\ {\isacharparenleft}{\kern0pt}\isaconst{FR}\ \isavar{R}\ {\isacharbrackleft}{\kern0pt}{\isacharbrackright}{\kern0pt}{\isacharparenright}{\kern0pt}{\isacharparenright}{\kern0pt}\ {\isacharparenleft}{\kern0pt}\isaconst{id{\isadigit{1}}{\isacharunderscore}{\kern0pt}rN}\ {\isacharparenleft}{\kern0pt}\isaconst{FP}\ \isavar{A}\ \isaconst{TZ}{\isacharparenright}{\kern0pt}{\isacharparenright}{\kern0pt}\ {\isasymnoteq}\ \isaconst{id{\isadigit{1}}{\isacharunderscore}{\kern0pt}rN}\ {\isacharparenleft}{\kern0pt}\isaconst{id{\isadigit{1}}{\isacharunderscore}{\kern0pt}star}\ \isavar{A}\ {\isacharparenleft}{\kern0pt}\isaconst{FAll}\ {\isacharparenleft}{\kern0pt}\isaconst{FR}\ \isavar{R}\ {\isacharbrackleft}{\kern0pt}{\isacharbrackright}{\kern0pt}{\isacharparenright}{\kern0pt}{\isacharparenright}{\kern0pt}\ {\isacharparenleft}{\kern0pt}\isaconst{FP}\ \isavar{A}\ \isaconst{TZ}{\isacharparenright}{\kern0pt}{\isacharparenright}{\kern0pt}}%
}%
\SNIP{SIGA-Paper-Statements:thm:id1-rN-star-0}{%
\isakeywordONE{thm}\isamarkupfalse%
\ id{\isadigit{1}}{\isacharunderscore}{\kern0pt}rN{\isacharunderscore}{\kern0pt}star%
\isanewline%
}%
\SNIP{SIGA-Paper-Statements:thm:id1-rN-star-1}{%
\isa{\isaconst{id{\isadigit{1}}{\isacharunderscore}{\kern0pt}rN}\ {\isacharparenleft}{\kern0pt}\isaconst{id{\isadigit{1}}{\isacharunderscore}{\kern0pt}star}\ \isavar{A}\ \isavar{F}\ \isavar{C}{\isacharparenright}{\kern0pt}\ {\isacharequal}{\kern0pt}\ \isaconst{id{\isadigit{1}}{\isacharunderscore}{\kern0pt}star}\ \isavar{A}\ {\isacharparenleft}{\kern0pt}\isaconst{id{\isadigit{1}}{\isacharunderscore}{\kern0pt}rN}\ \isavar{F}{\isacharparenright}{\kern0pt}\ {\isacharparenleft}{\kern0pt}\isaconst{id{\isadigit{1}}{\isacharunderscore}{\kern0pt}rN}\ \isavar{C}{\isacharparenright}{\kern0pt}}%
}%
\SNIP{SIGA-Paper-Statements:thm:id1i-numN-kb-0}{%
\isakeywordONE{thm}\isamarkupfalse%
\ id{\isadigit{1}}i{\isacharunderscore}{\kern0pt}numN{\isacharunderscore}{\kern0pt}kb%
\isanewline%
}%
\SNIP{SIGA-Paper-Statements:thm:id1i-numN-kb-1}{%
\isa{\isaconst{id{\isadigit{1}}i{\isacharunderscore}{\kern0pt}D}\ {\isacharparenleft}{\kern0pt}\isaconst{id{\isadigit{1}}i{\isacharunderscore}{\kern0pt}kb}\ \isavar{k{\isadigit{0}}{\isachardot}{\kern0pt}{\isadigit{0}}}{\isacharparenright}{\kern0pt}\ \isavar{m}\ {\isacharparenleft}{\kern0pt}\isaconst{FNat}\ {\isacharparenleft}{\kern0pt}\isaconst{id{\isadigit{1}}{\isacharunderscore}{\kern0pt}num}\ \isavar{k{\isadigit{0}}{\isachardot}{\kern0pt}{\isadigit{0}}}{\isacharparenright}{\kern0pt}\ {\isasymtriangleright}\ \isavar{{\isasymGamma}}{\isacharparenright}{\kern0pt}}%
}%
\SNIP{SIGA-Paper-Statements:thm:id1i-numN-v-0}{%
\isakeywordONE{thm}\isamarkupfalse%
\ id{\isadigit{1}}i{\isacharunderscore}{\kern0pt}numN{\isacharunderscore}{\kern0pt}v%
\isanewline%
}%
\SNIP{SIGA-Paper-Statements:thm:id1i-numN-v-1}{%
\isa{\isaconst{FNNat}\ {\isacharparenleft}{\kern0pt}\isaconst{id{\isadigit{1}}{\isacharunderscore}{\kern0pt}num}\ \isavar{v}{\isacharparenright}{\kern0pt}\ {\isacharbar}{\kern0pt}{\isasymin}{\isacharbar}{\kern0pt}\ \isavar{{\isasymGamma}}\ {\isasymLongrightarrow}\ \isaconst{id{\isadigit{1}}i{\isacharunderscore}{\kern0pt}D}\ {\isacharparenleft}{\kern0pt}\isaconst{id{\isadigit{1}}i{\isacharunderscore}{\kern0pt}kb}\ \isavar{k{\isadigit{0}}{\isachardot}{\kern0pt}{\isadigit{0}}}{\isacharparenright}{\kern0pt}\ \isavar{m}\ {\isacharparenleft}{\kern0pt}\isaconst{FNat}\ {\isacharparenleft}{\kern0pt}\isaconst{id{\isadigit{1}}{\isacharunderscore}{\kern0pt}num}\ {\isacharparenleft}{\kern0pt}\isavar{v}\ {\isacharplus}{\kern0pt}\ \isavar{k{\isadigit{0}}{\isachardot}{\kern0pt}{\isadigit{0}}}{\isacharparenright}{\kern0pt}{\isacharparenright}{\kern0pt}\ {\isasymtriangleright}\ \isavar{{\isasymGamma}}{\isacharparenright}{\kern0pt}}%
}%
\SNIP{SIGA-Paper-Statements:context:rga+63-0}{%
\isakeywordONE{context}\isamarkupfalse%
\ rga%
}%
\SNIP{SIGA-Paper-Statements:thm:cv5-specp-ok-0}{%
\isakeywordONE{thm}\isamarkupfalse%
\ cv{\isadigit{5}}{\isacharunderscore}{\kern0pt}specp{\isacharunderscore}{\kern0pt}ok%
\isanewline%
}%
\SNIP{SIGA-Paper-Statements:thm:cv5-specp-ok-1}{%
\isa{\isaconst{sit{\isacharunderscore}{\kern0pt}spec{\isacharunderscore}{\kern0pt}ok}\ {\isacharparenleft}{\kern0pt}\isaconst{cv{\isadigit{5}}{\isacharunderscore}{\kern0pt}specp}\ \isavar{sd}\ \isavar{kd}\ \isavar{ld}\ \isavar{k}{\isacharparenright}{\kern0pt}}%
}%
\SNIP{SIGA-Paper-Statements:thm:cv5p-W1-0}{%
\isakeywordONE{thm}\isamarkupfalse%
\ cv{\isadigit{5}}p{\isacharunderscore}{\kern0pt}W{\isadigit{1}}%
\isanewline%
}%
\SNIP{SIGA-Paper-Statements:thm:cv5p-W1-1}{%
\isa{\isavar{u}\ {\isacharless}{\kern0pt}\ \isavar{k}\ {\isasymLongrightarrow}\ \isaconst{sit{\isacharunderscore}{\kern0pt}derives}\ {\isacharparenleft}{\kern0pt}\isaconst{cv{\isadigit{5}}{\isacharunderscore}{\kern0pt}specp}\ \isavar{sd}\ \isavar{kd}\ \isavar{ld}\ \isavar{k}{\isacharparenright}{\kern0pt}\ \isavar{D}\ \isavar{G}\ {\isacharparenleft}{\kern0pt}\isaconst{sit{\isacharunderscore}{\kern0pt}CloAx}\ \isavar{u}\ {\isacharparenleft}{\kern0pt}\isaconst{cv{\isadigit{5}}{\isacharunderscore}{\kern0pt}Mp}\ \isavar{sd}\ \isavar{kd}\ \isavar{u}{\isacharparenright}{\kern0pt}\ {\isacharparenleft}{\kern0pt}\isaconst{cv{\isadigit{5}}{\isacharunderscore}{\kern0pt}Rp}\ \isavar{sd}\ \isavar{kd}\ \isavar{ld}\ \isavar{u}{\isacharparenright}{\kern0pt}{\isacharparenright}{\kern0pt}}%
}%
\SNIP{SIGA-Paper-Statements:thm:cv5p-W2-x-0}{%
\isakeywordONE{thm}\isamarkupfalse%
\ cv{\isadigit{5}}p{\isacharunderscore}{\kern0pt}W{\isadigit{2}}{\isacharunderscore}{\kern0pt}x%
\isanewline%
}%
\SNIP{SIGA-Paper-Statements:thm:cv5p-W2-x-1}{%
\isa{{\isasymlbrakk}\isavar{u}\ {\isacharless}{\kern0pt}\ \isavar{k}{\isacharsemicolon}{\kern0pt}\ \isaconst{set}\ {\isacharparenleft}{\kern0pt}\isaconst{sit{\isacharunderscore}{\kern0pt}fvs}\ \isavar{F}{\isacharparenright}{\kern0pt}\ {\isasymsubseteq}\ {\isacharbraceleft}{\kern0pt}{\isadigit{0}}{\isacharbraceright}{\kern0pt}{\isacharsemicolon}{\kern0pt}\ \isaconst{sit{\isacharunderscore}{\kern0pt}wf}\ {\isacharparenleft}{\kern0pt}\isaconst{cv{\isadigit{5}}{\isacharunderscore}{\kern0pt}specp}\ \isavar{sd}\ \isavar{kd}\ \isavar{ld}\ \isavar{k}{\isacharparenright}{\kern0pt}\ \isavar{F}{\isasymrbrakk}\ {\isasymLongrightarrow}\ \isaconst{sit{\isacharunderscore}{\kern0pt}derives}\ {\isacharparenleft}{\kern0pt}\isaconst{cv{\isadigit{5}}{\isacharunderscore}{\kern0pt}specp}\ \isavar{sd}\ \isavar{kd}\ \isavar{ld}\ \isavar{k}{\isacharparenright}{\kern0pt}\ \isavar{D}\ \isavar{G}\ {\isacharparenleft}{\kern0pt}\isaconst{sit{\isacharunderscore}{\kern0pt}IndAx}\ \isavar{u}\ {\isacharparenleft}{\kern0pt}\isaconst{cv{\isadigit{5}}{\isacharunderscore}{\kern0pt}Mp}\ \isavar{sd}\ \isavar{kd}\ \isavar{u}{\isacharparenright}{\kern0pt}\ {\isacharparenleft}{\kern0pt}\isaconst{cv{\isadigit{5}}{\isacharunderscore}{\kern0pt}Rp}\ \isavar{sd}\ \isavar{kd}\ \isavar{ld}\ \isavar{u}{\isacharparenright}{\kern0pt}\ \isavar{F}{\isacharparenright}{\kern0pt}}%
}%
\SNIP{SIGA-Paper-Statements:thm:cv5p-W-inv-0}{%
\isakeywordONE{thm}\isamarkupfalse%
\ cv{\isadigit{5}}p{\isacharunderscore}{\kern0pt}W{\isacharunderscore}{\kern0pt}inv%
\isanewline%
}%
\SNIP{SIGA-Paper-Statements:thm:cv5p-W-inv-1}{%
\isa{\isavar{u}\ {\isacharless}{\kern0pt}\ \isavar{k}\ {\isasymLongrightarrow}\ \isaconst{sit{\isacharunderscore}{\kern0pt}derives}\ {\isacharparenleft}{\kern0pt}\isaconst{cv{\isadigit{5}}{\isacharunderscore}{\kern0pt}specp}\ \isavar{sd}\ \isavar{kd}\ \isavar{ld}\ \isavar{k}{\isacharparenright}{\kern0pt}\ \isavar{D}\ \isavar{G}\ {\isacharparenleft}{\kern0pt}\isaconst{sitAll}\ {\isacharparenleft}{\kern0pt}\isaconst{sitImp}\ {\isacharparenleft}{\kern0pt}\isaconst{sitP}\ \isavar{u}\ {\isacharparenleft}{\kern0pt}\isaconst{sitV}\ {\isadigit{0}}{\isacharparenright}{\kern0pt}{\isacharparenright}{\kern0pt}\ {\isacharparenleft}{\kern0pt}\isaconst{sit{\isacharunderscore}{\kern0pt}cloF}\ {\isacharparenleft}{\kern0pt}\isaconst{cv{\isadigit{5}}{\isacharunderscore}{\kern0pt}Mp}\ \isavar{sd}\ \isavar{kd}\ \isavar{u}{\isacharparenright}{\kern0pt}\ {\isacharparenleft}{\kern0pt}\isaconst{cv{\isadigit{5}}{\isacharunderscore}{\kern0pt}Rp}\ \isavar{sd}\ \isavar{kd}\ \isavar{ld}\ \isavar{u}{\isacharparenright}{\kern0pt}\ {\isacharparenleft}{\kern0pt}\isaconst{sitP}\ \isavar{u}\ {\isacharparenleft}{\kern0pt}\isaconst{sitV}\ {\isadigit{0}}{\isacharparenright}{\kern0pt}{\isacharparenright}{\kern0pt}{\isacharparenright}{\kern0pt}{\isacharparenright}{\kern0pt}{\isacharparenright}{\kern0pt}}%
}%
\SNIP{SIGA-Paper-Statements:thm:cv5-interp-AE-0}{%
\isakeywordONE{thm}\isamarkupfalse%
\ cv{\isadigit{5}}{\isacharunderscore}{\kern0pt}interp{\isacharunderscore}{\kern0pt}AE%
\isanewline%
}%
\SNIP{SIGA-Paper-Statements:thm:cv5-interp-AE-1}{%
\isa{\isaconst{sit{\isacharunderscore}{\kern0pt}derives}\ {\isacharparenleft}{\kern0pt}\isaconst{cv{\isadigit{5}}{\isacharunderscore}{\kern0pt}spec}\ \isavar{k}{\isacharparenright}{\kern0pt}\ {\isacharbraceleft}{\kern0pt}{\isacharbar}{\kern0pt}{\isacharbar}{\kern0pt}{\isacharbraceright}{\kern0pt}\ {\isacharbraceleft}{\kern0pt}{\isacharbar}{\kern0pt}{\isacharbar}{\kern0pt}{\isacharbraceright}{\kern0pt}\ {\isacharparenleft}{\kern0pt}\isaconst{sitAll}\ {\isacharparenleft}{\kern0pt}\isaconst{sitEx}\ {\isacharparenleft}{\kern0pt}\isaconst{sitEq}\ {\isacharparenleft}{\kern0pt}\isaconst{sitC}\ \isavar{f}\ {\isacharparenleft}{\kern0pt}\isaconst{sitV}\ {\isadigit{1}}{\isacharparenright}{\kern0pt}\ {\isacharparenleft}{\kern0pt}\isaconst{sitV}\ {\isadigit{0}}{\isacharparenright}{\kern0pt}{\isacharparenright}{\kern0pt}\ \isaconst{sitZ}{\isacharparenright}{\kern0pt}{\isacharparenright}{\kern0pt}{\isacharparenright}{\kern0pt}\ {\isasymLongrightarrow}\ \isaconst{prf{\isacharunderscore}{\kern0pt}derives{\isachardot}{\kern0pt}entails}\ {\isacharparenleft}{\kern0pt}\isaconst{sri{\isacharunderscore}{\kern0pt}host{\isachardot}{\kern0pt}sri{\isacharunderscore}{\kern0pt}derives}\ \isaconst{rku{\isacharunderscore}{\kern0pt}E}\ \isaconst{rku{\isacharunderscore}{\kern0pt}ar}\ \isaconst{rku{\isacharunderscore}{\kern0pt}ante}\ {\isacharparenleft}{\kern0pt}\isaconst{sri{\isacharunderscore}{\kern0pt}tab{\isachardot}{\kern0pt}sgf{\isacharunderscore}{\kern0pt}gfix}\ \isaconst{rku{\isacharunderscore}{\kern0pt}E}\ \isaconst{rku{\isacharunderscore}{\kern0pt}ar}{\isacharparenright}{\kern0pt}\ {\isacharparenleft}{\kern0pt}{\isasymlambda}{\isacharunderscore}{\kern0pt}\ {\isacharunderscore}{\kern0pt}{\isachardot}{\kern0pt}\ {\isacharbrackleft}{\kern0pt}{\isacharbrackright}{\kern0pt}{\isacharparenright}{\kern0pt}{\isacharparenright}{\kern0pt}\ {\isasymemptyset}\ {\isacharparenleft}{\kern0pt}\isaconst{allq}\ {\isacharparenleft}{\kern0pt}\isaconst{exq}\ {\isacharparenleft}{\kern0pt}\isaconst{cmp}\ \isavar{f}\ \isactrlbold {\isasymcdot}\ \isaconst{trmVar}\ {\isadigit{1}}\ \isactrlbold {\isasymcdot}\ \isactrlbold v\isactrlsub {\isadigit{0}}\ \isactrlbold {\isacharequal}{\kern0pt}\ \isactrlbold {\isadigit{0}}{\isacharparenright}{\kern0pt}{\isacharparenright}{\kern0pt}{\isacharparenright}{\kern0pt}}%
}%
\SNIP{SIGA-Paper-Statements:thm:cv5-interp-dar-0}{%
\isakeywordONE{thm}\isamarkupfalse%
\ cv{\isadigit{5}}{\isacharunderscore}{\kern0pt}interp{\isacharunderscore}{\kern0pt}dar%
\isanewline%
}%
\SNIP{SIGA-Paper-Statements:thm:cv5-interp-dar-1}{%
\isa{{\isasymlbrakk}\isaconst{sit{\isacharunderscore}{\kern0pt}derives}\ {\isacharparenleft}{\kern0pt}\isaconst{cv{\isadigit{5}}{\isacharunderscore}{\kern0pt}spec}\ \isavar{k}{\isacharparenright}{\kern0pt}\ {\isacharbraceleft}{\kern0pt}{\isacharbar}{\kern0pt}{\isacharbar}{\kern0pt}{\isacharbraceright}{\kern0pt}\ {\isacharbraceleft}{\kern0pt}{\isacharbar}{\kern0pt}{\isacharbar}{\kern0pt}{\isacharbraceright}{\kern0pt}\ \isavar{C}{\isacharsemicolon}{\kern0pt}\ \isaconst{sit{\isacharunderscore}{\kern0pt}dar}\ \isavar{C}{\isasymrbrakk}\ {\isasymLongrightarrow}\ \isaconst{prf{\isacharunderscore}{\kern0pt}derives{\isachardot}{\kern0pt}entails}\ {\isacharparenleft}{\kern0pt}\isaconst{sri{\isacharunderscore}{\kern0pt}host{\isachardot}{\kern0pt}sri{\isacharunderscore}{\kern0pt}derives}\ \isaconst{rku{\isacharunderscore}{\kern0pt}E}\ \isaconst{rku{\isacharunderscore}{\kern0pt}ar}\ \isaconst{rku{\isacharunderscore}{\kern0pt}ante}\ {\isacharparenleft}{\kern0pt}\isaconst{sri{\isacharunderscore}{\kern0pt}tab{\isachardot}{\kern0pt}sgf{\isacharunderscore}{\kern0pt}gfix}\ \isaconst{rku{\isacharunderscore}{\kern0pt}E}\ \isaconst{rku{\isacharunderscore}{\kern0pt}ar}{\isacharparenright}{\kern0pt}\ {\isacharparenleft}{\kern0pt}{\isasymlambda}{\isacharunderscore}{\kern0pt}\ {\isacharunderscore}{\kern0pt}{\isachardot}{\kern0pt}\ {\isacharbrackleft}{\kern0pt}{\isacharbrackright}{\kern0pt}{\isacharparenright}{\kern0pt}{\isacharparenright}{\kern0pt}\ {\isasymemptyset}\ {\isacharparenleft}{\kern0pt}\isaconst{sit{\isacharunderscore}{\kern0pt}rgd}\ \isavar{C}{\isacharparenright}{\kern0pt}}%
}%
\SNIP{SIGA-Paper-Statements:thm:cv5-consistent-0}{%
\isakeywordONE{thm}\isamarkupfalse%
\ cv{\isadigit{5}}{\isacharunderscore}{\kern0pt}consistent%
\isanewline%
}%
\SNIP{SIGA-Paper-Statements:thm:cv5-consistent-1}{%
\isa{{\isasymnot}\ \isaconst{sit{\isacharunderscore}{\kern0pt}derives}\ {\isacharparenleft}{\kern0pt}\isaconst{cv{\isadigit{5}}{\isacharunderscore}{\kern0pt}spec}\ \isavar{k}{\isacharparenright}{\kern0pt}\ {\isacharbraceleft}{\kern0pt}{\isacharbar}{\kern0pt}{\isacharbar}{\kern0pt}{\isacharbraceright}{\kern0pt}\ {\isacharbraceleft}{\kern0pt}{\isacharbar}{\kern0pt}{\isacharbar}{\kern0pt}{\isacharbraceright}{\kern0pt}\ \isaconst{sitBot}}%
}%
\SNIP{SIGA-Paper-Statements:thm:cv5-Sd-read-0}{%
\isakeywordONE{thm}\isamarkupfalse%
\ cv{\isadigit{5}}{\isacharunderscore}{\kern0pt}Sd{\isacharunderscore}{\kern0pt}read%
\isanewline%
}%
\SNIP{SIGA-Paper-Statements:thm:cv5-Sd-read-1}{%
\isa{{\isacharparenleft}{\kern0pt}\isaconst{pr{\isadigit{2}}fi}\ \isaconst{cv{\isadigit{5}}SdIdx}\ \isavar{x}\ \isavar{u}\ {\isacharequal}{\kern0pt}\ {\isadigit{0}}{\isacharparenright}{\kern0pt}\ {\isacharequal}{\kern0pt}\ {\isacharparenleft}{\kern0pt}{\isasymexists}\isabound{c}{\isachardot}{\kern0pt}\ \isavar{x}\ {\isacharequal}{\kern0pt}\ \isaconst{cv{\isadigit{5}}{\isacharunderscore}{\kern0pt}code}\ \isabound{c}\ {\isasymand}\ \isaconst{cv{\isadigit{5}}{\isacharunderscore}{\kern0pt}OT}\ \isabound{c}\ {\isasymand}\ \isaconst{cv{\isadigit{5}}{\isacharunderscore}{\kern0pt}S}\ \isabound{c}\ {\isasymle}\ \isavar{u}{\isacharparenright}{\kern0pt}}%
}%
\SNIP{SIGA-Paper-Statements:thm:cv5-Kd-read-0}{%
\isakeywordONE{thm}\isamarkupfalse%
\ cv{\isadigit{5}}{\isacharunderscore}{\kern0pt}Kd{\isacharunderscore}{\kern0pt}read%
\isanewline%
}%
\SNIP{SIGA-Paper-Statements:thm:cv5-Kd-read-1}{%
\isa{{\isacharparenleft}{\kern0pt}\isaconst{pr{\isadigit{2}}fi}\ \isaconst{cv{\isadigit{5}}KdIdx}\ \isavar{z}\ {\isasymlangle}\isavar{u}{\isacharcomma}{\kern0pt}\isavar{x}{\isasymrangle}\ {\isacharequal}{\kern0pt}\ {\isadigit{0}}{\isacharparenright}{\kern0pt}\ {\isacharequal}{\kern0pt}\ {\isacharparenleft}{\kern0pt}{\isasymexists}\isabound{c}\ \isabound{a}{\isachardot}{\kern0pt}\ \isavar{x}\ {\isacharequal}{\kern0pt}\ \isaconst{cv{\isadigit{5}}{\isacharunderscore}{\kern0pt}code}\ \isabound{c}\ {\isasymand}\ \isaconst{cv{\isadigit{5}}{\isacharunderscore}{\kern0pt}OT}\ \isabound{c}\ {\isasymand}\ \isavar{z}\ {\isacharequal}{\kern0pt}\ \isaconst{cv{\isadigit{5}}{\isacharunderscore}{\kern0pt}code}\ \isabound{a}\ {\isasymand}\ \isabound{a}\ {\isasymin}\ \isaconst{set}\ {\isacharparenleft}{\kern0pt}\isaconst{cv{\isadigit{5}}{\isacharunderscore}{\kern0pt}K}\ \isavar{u}\ \isabound{c}{\isacharparenright}{\kern0pt}{\isacharparenright}{\kern0pt}}%
}%
\SNIP{SIGA-Paper-Statements:thm:cv5-Ld-read-0}{%
\isakeywordONE{thm}\isamarkupfalse%
\ cv{\isadigit{5}}{\isacharunderscore}{\kern0pt}Ld{\isacharunderscore}{\kern0pt}read%
\isanewline%
}%
\SNIP{SIGA-Paper-Statements:thm:cv5-Ld-read-1}{%
\isa{{\isacharparenleft}{\kern0pt}\isaconst{pr{\isadigit{2}}fi}\ \isaconst{cv{\isadigit{5}}LdIdx}\ \isavar{y}\ \isavar{x}\ {\isacharequal}{\kern0pt}\ {\isadigit{0}}{\isacharparenright}{\kern0pt}\ {\isacharequal}{\kern0pt}\ {\isacharparenleft}{\kern0pt}{\isasymexists}\isabound{a}\ \isabound{b}{\isachardot}{\kern0pt}\ \isavar{y}\ {\isacharequal}{\kern0pt}\ \isaconst{cv{\isadigit{5}}{\isacharunderscore}{\kern0pt}code}\ \isabound{a}\ {\isasymand}\ \isavar{x}\ {\isacharequal}{\kern0pt}\ \isaconst{cv{\isadigit{5}}{\isacharunderscore}{\kern0pt}code}\ \isabound{b}\ {\isasymand}\ \isaconst{cv{\isadigit{5}}{\isacharunderscore}{\kern0pt}OT}\ \isabound{a}\ {\isasymand}\ \isaconst{cv{\isadigit{5}}{\isacharunderscore}{\kern0pt}OT}\ \isabound{b}\ {\isasymand}\ \isaconst{cv{\isadigit{5}}{\isacharunderscore}{\kern0pt}lt}\ \isabound{a}\ \isabound{b}{\isacharparenright}{\kern0pt}}%
}%
\SNIP{SIGA-Paper-Statements:thm:idv-shift-0}{%
\isakeywordONE{thm}\isamarkupfalse%
\ idv{\isacharunderscore}{\kern0pt}shift%
\isanewline%
}%
\SNIP{SIGA-Paper-Statements:thm:idv-shift-1}{%
\isa{\isaconst{idv{\isacharunderscore}{\kern0pt}prv}\ \isavar{v}\ {\isacharparenleft}{\kern0pt}\isaconst{VAll}\ {\isacharparenleft}{\kern0pt}\isaconst{VEx}\ {\isacharparenleft}{\kern0pt}\isaconst{VR}\ \isavar{P}\ {\isacharbrackleft}{\kern0pt}\isaconst{TV}\ {\isadigit{1}}{\isacharcomma}{\kern0pt}\ \isaconst{TV}\ {\isadigit{0}}{\isacharbrackright}{\kern0pt}{\isacharparenright}{\kern0pt}{\isacharparenright}{\kern0pt}{\isacharparenright}{\kern0pt}\ {\isasymLongrightarrow}\ \isaconst{idv{\isacharunderscore}{\kern0pt}prv}\ \isavar{v}\ {\isacharparenleft}{\kern0pt}\isaconst{idv{\isacharunderscore}{\kern0pt}Tsh}\ \isavar{P}{\isacharparenright}{\kern0pt}}%
}%
\SNIP{SIGA-Paper-Statements:thm:idv-prv-mono-0}{%
\isakeywordONE{thm}\isamarkupfalse%
\ idv{\isacharunderscore}{\kern0pt}prv{\isacharunderscore}{\kern0pt}mono%
\isanewline%
}%
\SNIP{SIGA-Paper-Statements:thm:idv-prv-mono-1}{%
\isa{{\isasymlbrakk}\isaconst{idv{\isacharunderscore}{\kern0pt}prv}\ \isavar{v}\ \isavar{A}{\isacharsemicolon}{\kern0pt}\ \isavar{v}\ {\isasymle}\ \isavar{v{\isacharprime}{\kern0pt}}{\isasymrbrakk}\ {\isasymLongrightarrow}\ \isaconst{idv{\isacharunderscore}{\kern0pt}prv}\ \isavar{v{\isacharprime}{\kern0pt}}\ \isavar{A}}%
}%
\SNIP{SIGA-Paper-Statements:thm:idv-prv-Tot-0}{%
\isakeywordONE{thm}\isamarkupfalse%
\ idv{\isacharunderscore}{\kern0pt}prv{\isacharunderscore}{\kern0pt}Tot%
\isanewline%
}%
\SNIP{SIGA-Paper-Statements:thm:idv-prv-Tot-1}{%
\isa{\isaconst{idv{\isacharunderscore}{\kern0pt}prv}\ \isavar{v}\ {\isacharparenleft}{\kern0pt}\isaconst{idv{\isacharunderscore}{\kern0pt}Tot}\ \isavar{I}{\isacharparenright}{\kern0pt}}%
}%
\SNIP{SIGA-Paper-Statements:thm:idv-thm40-0}{%
\isakeywordONE{thm}\isamarkupfalse%
\ idv{\isacharunderscore}{\kern0pt}thm{\isadigit{4}}{\isadigit{0}}%
\isanewline%
}%
\SNIP{SIGA-Paper-Statements:thm:idv-thm40-1}{%
\isa{{\isasymlbrakk}\isaconst{idv{\isacharunderscore}{\kern0pt}prv}\ \isavar{v}\ {\isacharparenleft}{\kern0pt}\isaconst{VAll}\ {\isacharparenleft}{\kern0pt}\isaconst{VEx}\ \isavar{{\isasymphi}}{\isacharparenright}{\kern0pt}{\isacharparenright}{\kern0pt}{\isacharsemicolon}{\kern0pt}\ \isaconst{idv{\isacharunderscore}{\kern0pt}sig{\isadigit{1}}}\ \isavar{{\isasymphi}}{\isasymrbrakk}\ {\isasymLongrightarrow}\ {\isasymexists}\isabound{p}{\isachardot}{\kern0pt}\ {\isasymforall}\isabound{n}{\isasymge}\isabound{p}{\isachardot}{\kern0pt}\ {\isasymexists}\isabound{k}{\isacharless}{\kern0pt}\isaconst{b{\isadigit{8}}{\isadigit{7}}c{\isacharunderscore}{\kern0pt}H}\ {\isacharparenleft}{\kern0pt}\isaconst{b{\isadigit{8}}{\isadigit{7}}c{\isacharunderscore}{\kern0pt}c}\ \isavar{v}\ \isabound{n}{\isacharparenright}{\kern0pt}\ {\isadigit{1}}{\isachardot}{\kern0pt}\ \isaconst{idv{\isacharunderscore}{\kern0pt}true}\ {\isacharparenleft}{\kern0pt}\isaconst{idv{\isacharunderscore}{\kern0pt}inst}\ {\isacharparenleft}{\kern0pt}\isaconst{id{\isadigit{1}}{\isacharunderscore}{\kern0pt}num}\ \isabound{n}{\isacharparenright}{\kern0pt}\ {\isacharparenleft}{\kern0pt}\isaconst{idv{\isacharunderscore}{\kern0pt}inst}\ {\isacharparenleft}{\kern0pt}\isaconst{id{\isadigit{1}}{\isacharunderscore}{\kern0pt}num}\ \isabound{k}{\isacharparenright}{\kern0pt}\ \isavar{{\isasymphi}}{\isacharparenright}{\kern0pt}{\isacharparenright}{\kern0pt}}%
}%
\SNIP{SIGA-Paper-Statements:thm:idv-not-B87-0}{%
\isakeywordONE{thm}\isamarkupfalse%
\ idv{\isacharunderscore}{\kern0pt}not{\isacharunderscore}{\kern0pt}B{\isadigit{8}}{\isadigit{7}}%
\isanewline%
}%
\SNIP{SIGA-Paper-Statements:thm:idv-not-B87-1}{%
\isa{{\isasymnot}\ \isaconst{idv{\isacharunderscore}{\kern0pt}prv}\ \isavar{v}\ {\isacharparenleft}{\kern0pt}\isaconst{idv{\isacharunderscore}{\kern0pt}B{\isadigit{8}}{\isadigit{7}}T}\ \isavar{v}{\isacharparenright}{\kern0pt}\ {\isasymand}\ {\isasymnot}\ \isaconst{idv{\isacharunderscore}{\kern0pt}prv}\ \isavar{v}\ {\isacharparenleft}{\kern0pt}\isaconst{idv{\isacharunderscore}{\kern0pt}B{\isadigit{8}}{\isadigit{7}}S}\ \isavar{v}{\isacharparenright}{\kern0pt}}%
}%
\SNIP{SIGA-Paper-Statements:thm:idv-prv-sent-ctrl-0}{%
\isakeywordONE{thm}\isamarkupfalse%
\ idv{\isacharunderscore}{\kern0pt}prv{\isacharunderscore}{\kern0pt}sent{\isacharunderscore}{\kern0pt}ctrl%
\isanewline%
}%
\SNIP{SIGA-Paper-Statements:thm:idv-prv-sent-ctrl-1}{%
\isa{{\isasymnot}\ \isaconst{idv{\isacharunderscore}{\kern0pt}prv}\ \isavar{v}\ {\isacharparenleft}{\kern0pt}\isaconst{VR}\ {\isacharparenleft}{\kern0pt}{\isasymlambda}{\isacharunderscore}{\kern0pt}{\isachardot}{\kern0pt}\ \isaconst{False}{\isacharparenright}{\kern0pt}\ {\isacharbrackleft}{\kern0pt}{\isacharbrackright}{\kern0pt}{\isacharparenright}{\kern0pt}}%
}%
\SNIP{SIGA-Paper-Statements:thm:idv-prv-consistent-0}{%
\isakeywordONE{thm}\isamarkupfalse%
\ idv{\isacharunderscore}{\kern0pt}prv{\isacharunderscore}{\kern0pt}consistent%
\isanewline%
}%
\SNIP{SIGA-Paper-Statements:thm:idv-prv-consistent-1}{%
\isa{{\isasymnot}\ {\isacharparenleft}{\kern0pt}\isaconst{idv{\isacharunderscore}{\kern0pt}prv}\ \isavar{v}\ \isavar{A}\ {\isasymand}\ \isaconst{idv{\isacharunderscore}{\kern0pt}prv}\ \isavar{v}\ {\isacharparenleft}{\kern0pt}\isaconst{idv{\isacharunderscore}{\kern0pt}neg}\ \isavar{A}{\isacharparenright}{\kern0pt}{\isacharparenright}{\kern0pt}}%
}%
\SNIP{SIGA-Paper-Statements:thm:idv-prv-ctrl-0}{%
\isakeywordONE{thm}\isamarkupfalse%
\ idv{\isacharunderscore}{\kern0pt}prv{\isacharunderscore}{\kern0pt}ctrl%
\isanewline%
}%
\SNIP{SIGA-Paper-Statements:thm:idv-prv-ctrl-1}{%
\isa{\isaconst{idv{\isacharunderscore}{\kern0pt}prv}\ \isavar{v}\ {\isacharparenleft}{\kern0pt}\isaconst{VAll}\ {\isacharparenleft}{\kern0pt}\isaconst{VEx}\ {\isacharparenleft}{\kern0pt}\isaconst{VR}\ \isaconst{idv{\isacharunderscore}{\kern0pt}Eq}\ {\isacharbrackleft}{\kern0pt}\isaconst{TV}\ {\isadigit{1}}{\isacharcomma}{\kern0pt}\ \isaconst{TV}\ {\isadigit{0}}{\isacharbrackright}{\kern0pt}{\isacharparenright}{\kern0pt}{\isacharparenright}{\kern0pt}{\isacharparenright}{\kern0pt}}%
}%
\SNIP{SIGA-Paper-Statements:thm:idv-pl1-sound-0}{%
\isakeywordONE{thm}\isamarkupfalse%
\ idv{\isacharunderscore}{\kern0pt}pl{\isadigit{1}}{\isacharunderscore}{\kern0pt}sound%
\isanewline%
}%
\SNIP{SIGA-Paper-Statements:thm:idv-pl1-sound-1}{%
\isa{\isaconst{idv{\isacharunderscore}{\kern0pt}pl{\isadigit{1}}}\ \isavar{{\isasymGamma}}\ {\isasymLongrightarrow}\ {\isasymexists}\isabound{A}{\isacharbar}{\kern0pt}{\isasymin}{\isacharbar}{\kern0pt}\isavar{{\isasymGamma}}{\isachardot}{\kern0pt}\ \isaconst{idv{\isacharunderscore}{\kern0pt}sat}\ \isavar{Ns}\ \isavar{Pt}\ \isavar{Pl}\ \isavar{e}\ \isabound{A}}%
}%
\SNIP{SIGA-Paper-Statements:thm:idu-not-B87U-0}{%
\isakeywordONE{thm}\isamarkupfalse%
\ idu{\isacharunderscore}{\kern0pt}not{\isacharunderscore}{\kern0pt}B{\isadigit{8}}{\isadigit{7}}U%
\isanewline%
}%
\SNIP{SIGA-Paper-Statements:thm:idu-not-B87U-1}{%
\isa{{\isasymnot}\ \isaconst{idu{\isacharunderscore}{\kern0pt}prv}\ \isaconst{idu{\isacharunderscore}{\kern0pt}B{\isadigit{8}}{\isadigit{7}}SU}\ {\isasymand}\ {\isasymnot}\ \isaconst{idu{\isacharunderscore}{\kern0pt}prv}\ \isaconst{idu{\isacharunderscore}{\kern0pt}B{\isadigit{8}}{\isadigit{7}}TU}}%
}%
\SNIP{SIGA-Paper-Statements:thm:idv-prv-inst-0}{%
\isakeywordONE{thm}\isamarkupfalse%
\ idv{\isacharunderscore}{\kern0pt}prv{\isacharunderscore}{\kern0pt}inst%
\isanewline%
}%
\SNIP{SIGA-Paper-Statements:thm:idv-prv-inst-1}{%
\isa{\isaconst{idv{\isacharunderscore}{\kern0pt}prv}\ \isavar{v}\ {\isacharparenleft}{\kern0pt}\isaconst{VAll}\ \isavar{A}{\isacharparenright}{\kern0pt}\ {\isasymLongrightarrow}\ \isaconst{idv{\isacharunderscore}{\kern0pt}prv}\ \isavar{v}\ {\isacharparenleft}{\kern0pt}\isaconst{idv{\isacharunderscore}{\kern0pt}inst}\ {\isacharparenleft}{\kern0pt}\isaconst{id{\isadigit{1}}{\isacharunderscore}{\kern0pt}num}\ \isavar{c}{\isacharparenright}{\kern0pt}\ \isavar{A}{\isacharparenright}{\kern0pt}}%
}%
\SNIP{SIGA-Paper-Statements:thm:idv-pair-0}{%
\isakeywordONE{thm}\isamarkupfalse%
\ idv{\isacharunderscore}{\kern0pt}pair%
\isanewline%
}%
\SNIP{SIGA-Paper-Statements:thm:idv-pair-1}{%
\isa{\isaconst{idv{\isacharunderscore}{\kern0pt}prv}\ \isavar{w}\ {\isacharparenleft}{\kern0pt}\isaconst{VAll}\ {\isacharparenleft}{\kern0pt}\isaconst{VEx}\ {\isacharparenleft}{\kern0pt}\isaconst{VR}\ \isavar{P}\ {\isacharbrackleft}{\kern0pt}\isaconst{TV}\ {\isadigit{1}}{\isacharcomma}{\kern0pt}\ \isaconst{TV}\ {\isadigit{0}}{\isacharbrackright}{\kern0pt}{\isacharparenright}{\kern0pt}{\isacharparenright}{\kern0pt}{\isacharparenright}{\kern0pt}\ {\isasymLongrightarrow}\ \isaconst{idv{\isacharunderscore}{\kern0pt}prv}\ \isavar{w}\ {\isacharparenleft}{\kern0pt}\isaconst{VAll}\ {\isacharparenleft}{\kern0pt}\isaconst{VEx}\ {\isacharparenleft}{\kern0pt}\isaconst{VR}\ {\isacharparenleft}{\kern0pt}{\isasymlambda}\isabound{xs}{\isachardot}{\kern0pt}\ \isavar{P}\ {\isacharbrackleft}{\kern0pt}{\isasymlangle}\isavar{w}{\isacharcomma}{\kern0pt}\isabound{xs}\ {\isacharbang}{\kern0pt}\ {\isadigit{0}}{\isasymrangle}{\isacharcomma}{\kern0pt}\ \isabound{xs}\ {\isacharbang}{\kern0pt}\ {\isadigit{1}}{\isacharbrackright}{\kern0pt}{\isacharparenright}{\kern0pt}\ {\isacharbrackleft}{\kern0pt}\isaconst{TV}\ {\isadigit{1}}{\isacharcomma}{\kern0pt}\ \isaconst{TV}\ {\isadigit{0}}{\isacharbrackright}{\kern0pt}{\isacharparenright}{\kern0pt}{\isacharparenright}{\kern0pt}{\isacharparenright}{\kern0pt}}%
}%
\SNIP{SIGA-Paper-Statements:thm:idv-W-0}{%
\isakeywordONE{thm}\isamarkupfalse%
\ idv{\isacharunderscore}{\kern0pt}W%
\isanewline%
}%
\SNIP{SIGA-Paper-Statements:thm:idv-W-1}{%
\isa{\isaconst{idv{\isacharunderscore}{\kern0pt}prv}\ \isavar{v}\ {\isacharparenleft}{\kern0pt}\isaconst{idv{\isacharunderscore}{\kern0pt}TI}\ \isavar{R}\ {\isacharparenleft}{\kern0pt}\isaconst{idv{\isacharunderscore}{\kern0pt}F{\isadigit{0}}}\ \isavar{R}\ \isavar{S}{\isacharparenright}{\kern0pt}{\isacharparenright}{\kern0pt}\ {\isasymLongrightarrow}\ \isaconst{idv{\isacharunderscore}{\kern0pt}prv}\ \isavar{v}\ {\isacharparenleft}{\kern0pt}\isaconst{idv{\isacharunderscore}{\kern0pt}NDS}\ \isavar{R}\ \isavar{S}{\isacharparenright}{\kern0pt}}%
}%
\SNIP{SIGA-Paper-Statements:thm:idu-W-0}{%
\isakeywordONE{thm}\isamarkupfalse%
\ idu{\isacharunderscore}{\kern0pt}W%
\isanewline%
}%
\SNIP{SIGA-Paper-Statements:thm:idu-W-1}{%
\isa{\isaconst{idu{\isacharunderscore}{\kern0pt}prv}\ {\isacharparenleft}{\kern0pt}\isaconst{idv{\isacharunderscore}{\kern0pt}TI}\ \isavar{R}\ {\isacharparenleft}{\kern0pt}\isaconst{idv{\isacharunderscore}{\kern0pt}F{\isadigit{0}}}\ \isavar{R}\ \isavar{S}{\isacharparenright}{\kern0pt}{\isacharparenright}{\kern0pt}\ {\isasymLongrightarrow}\ \isaconst{idu{\isacharunderscore}{\kern0pt}prv}\ {\isacharparenleft}{\kern0pt}\isaconst{idv{\isacharunderscore}{\kern0pt}NDS}\ \isavar{R}\ \isavar{S}{\isacharparenright}{\kern0pt}}%
}%
\SNIP{SIGA-Paper-Statements:thm:idv-not-desc-0}{%
\isakeywordONE{thm}\isamarkupfalse%
\ idv{\isacharunderscore}{\kern0pt}not{\isacharunderscore}{\kern0pt}desc%
\isanewline%
}%
\SNIP{SIGA-Paper-Statements:thm:idv-not-desc-1}{%
\isa{{\isasymnot}\ \isaconst{idv{\isacharunderscore}{\kern0pt}prv}\ \isavar{k}\ {\isacharparenleft}{\kern0pt}\isaconst{idv{\isacharunderscore}{\kern0pt}Desc}\ \isavar{k}{\isacharparenright}{\kern0pt}\ {\isasymand}\ {\isasymnot}\ \isaconst{idv{\isacharunderscore}{\kern0pt}prv}\ \isavar{k}\ {\isacharparenleft}{\kern0pt}\isaconst{idv{\isacharunderscore}{\kern0pt}NDS}\ {\isacharparenleft}{\kern0pt}\isaconst{idv{\isacharunderscore}{\kern0pt}Rk}\ \isavar{k}{\isacharparenright}{\kern0pt}\ {\isacharparenleft}{\kern0pt}\isaconst{rga{\isachardot}{\kern0pt}oSeqIdx}\ \isavar{k}{\isacharparenright}{\kern0pt}{\isacharparenright}{\kern0pt}}%
}%
\SNIP{SIGA-Paper-Statements:thm:idv-not-TI-lv-0}{%
\isakeywordONE{thm}\isamarkupfalse%
\ idv{\isacharunderscore}{\kern0pt}not{\isacharunderscore}{\kern0pt}TI{\isacharunderscore}{\kern0pt}lv%
\isanewline%
}%
\SNIP{SIGA-Paper-Statements:thm:idv-not-TI-lv-1}{%
\isa{{\isasymnot}\ \isaconst{idv{\isacharunderscore}{\kern0pt}prv}\ \isavar{v}\ {\isacharparenleft}{\kern0pt}\isaconst{idv{\isacharunderscore}{\kern0pt}TI}\ {\isacharparenleft}{\kern0pt}\isaconst{idv{\isacharunderscore}{\kern0pt}Rk}\ \isavar{v}{\isacharparenright}{\kern0pt}\ {\isacharparenleft}{\kern0pt}\isaconst{idv{\isacharunderscore}{\kern0pt}F{\isadigit{0}}}\ {\isacharparenleft}{\kern0pt}\isaconst{idv{\isacharunderscore}{\kern0pt}Rk}\ \isavar{v}{\isacharparenright}{\kern0pt}\ {\isacharparenleft}{\kern0pt}\isaconst{rga{\isachardot}{\kern0pt}oSeqIdx}\ \isavar{v}{\isacharparenright}{\kern0pt}{\isacharparenright}{\kern0pt}{\isacharparenright}{\kern0pt}}%
}%
\SNIP{SIGA-Paper-Statements:thm:idv-TI-k-B87-0}{%
\isakeywordONE{thm}\isamarkupfalse%
\ idv{\isacharunderscore}{\kern0pt}TI{\isacharunderscore}{\kern0pt}k{\isacharunderscore}{\kern0pt}B{\isadigit{8}}{\isadigit{7}}%
\isanewline%
}%
\SNIP{SIGA-Paper-Statements:thm:idv-TI-k-B87-1}{%
\isa{\isaconst{idv{\isacharunderscore}{\kern0pt}prv}\ \isavar{v}\ {\isacharparenleft}{\kern0pt}\isaconst{idv{\isacharunderscore}{\kern0pt}TI}\ {\isacharparenleft}{\kern0pt}\isaconst{idv{\isacharunderscore}{\kern0pt}Rk}\ \isavar{k}{\isacharparenright}{\kern0pt}\ {\isacharparenleft}{\kern0pt}\isaconst{idv{\isacharunderscore}{\kern0pt}F{\isadigit{0}}}\ {\isacharparenleft}{\kern0pt}\isaconst{idv{\isacharunderscore}{\kern0pt}Rk}\ \isavar{k}{\isacharparenright}{\kern0pt}\ {\isacharparenleft}{\kern0pt}\isaconst{rga{\isachardot}{\kern0pt}oSeqIdx}\ \isavar{k}{\isacharparenright}{\kern0pt}{\isacharparenright}{\kern0pt}{\isacharparenright}{\kern0pt}\ {\isasymLongrightarrow}\ \isaconst{idv{\isacharunderscore}{\kern0pt}prv}\ \isavar{v}\ {\isacharparenleft}{\kern0pt}\isaconst{idv{\isacharunderscore}{\kern0pt}B{\isadigit{8}}{\isadigit{7}}S}\ \isavar{k}{\isacharparenright}{\kern0pt}}%
}%
\SNIP{SIGA-Paper-Statements:thm:idv-Lbh-rel-0}{%
\isakeywordONE{thm}\isamarkupfalse%
\ idv{\isacharunderscore}{\kern0pt}Lbh{\isacharunderscore}{\kern0pt}rel%
\isanewline%
}%
\SNIP{SIGA-Paper-Statements:thm:idv-Lbh-rel-1}{%
\isa{\isaconst{idv{\isacharunderscore}{\kern0pt}Lbh}\ {\isacharbrackleft}{\kern0pt}\isavar{y}{\isacharcomma}{\kern0pt}\ \isavar{x}{\isacharbrackright}{\kern0pt}\ {\isacharequal}{\kern0pt}\ {\isacharparenleft}{\kern0pt}{\isacharparenleft}{\kern0pt}\isavar{y}{\isacharcomma}{\kern0pt}\ \isavar{x}{\isacharparenright}{\kern0pt}\ {\isasymin}\ \isaconst{rga{\isachardot}{\kern0pt}accRelO}\ \isaconst{rga{\isachardot}{\kern0pt}bOpC}{\isacharparenright}{\kern0pt}}%
}%
\SNIP{SIGA-Paper-Statements:thm:idv-bh-desc-0}{%
\isakeywordONE{thm}\isamarkupfalse%
\ idv{\isacharunderscore}{\kern0pt}bh{\isacharunderscore}{\kern0pt}desc%
\isanewline%
}%
\SNIP{SIGA-Paper-Statements:thm:idv-bh-desc-1}{%
\isa{\isaconst{b{\isadigit{8}}{\isadigit{7}}{\isacharunderscore}{\kern0pt}seq}\ {\isadigit{1}}\ \isavar{n}\ \isavar{j}\ {\isasymnoteq}\ \isaconst{OZ}\ {\isasymLongrightarrow}\ \isaconst{idv{\isacharunderscore}{\kern0pt}Lbh}\ {\isacharbrackleft}{\kern0pt}\isaconst{pr{\isadigit{2}}fi}\ \isaconst{idv{\isacharunderscore}{\kern0pt}Sbh}\ \isavar{n}\ {\isacharparenleft}{\kern0pt}\isaconst{Suc}\ \isavar{j}{\isacharparenright}{\kern0pt}{\isacharcomma}{\kern0pt}\ \isaconst{pr{\isadigit{2}}fi}\ \isaconst{idv{\isacharunderscore}{\kern0pt}Sbh}\ \isavar{n}\ \isavar{j}{\isacharbrackright}{\kern0pt}}%
}%
\SNIP{SIGA-Paper-Statements:thm:idv-TIbh-B87-0}{%
\isakeywordONE{thm}\isamarkupfalse%
\ idv{\isacharunderscore}{\kern0pt}TIbh{\isacharunderscore}{\kern0pt}B{\isadigit{8}}{\isadigit{7}}%
\isanewline%
}%
\SNIP{SIGA-Paper-Statements:thm:idv-TIbh-B87-1}{%
\isa{\isaconst{idv{\isacharunderscore}{\kern0pt}prv}\ \isavar{v}\ {\isacharparenleft}{\kern0pt}\isaconst{idv{\isacharunderscore}{\kern0pt}TI}\ \isaconst{idv{\isacharunderscore}{\kern0pt}Lbh}\ {\isacharparenleft}{\kern0pt}\isaconst{idv{\isacharunderscore}{\kern0pt}F{\isadigit{0}}}\ \isaconst{idv{\isacharunderscore}{\kern0pt}Lbh}\ \isaconst{idv{\isacharunderscore}{\kern0pt}Sbh}{\isacharparenright}{\kern0pt}{\isacharparenright}{\kern0pt}\ {\isasymLongrightarrow}\ \isaconst{idv{\isacharunderscore}{\kern0pt}prv}\ \isavar{v}\ {\isacharparenleft}{\kern0pt}\isaconst{idv{\isacharunderscore}{\kern0pt}B{\isadigit{8}}{\isadigit{7}}S}\ {\isadigit{1}}{\isacharparenright}{\kern0pt}}%
}%
\SNIP{SIGA-Paper-Statements:thm:idv-not-TIbh1-0}{%
\isakeywordONE{thm}\isamarkupfalse%
\ idv{\isacharunderscore}{\kern0pt}not{\isacharunderscore}{\kern0pt}TIbh{\isadigit{1}}%
\isanewline%
}%
\SNIP{SIGA-Paper-Statements:thm:idv-not-TIbh1-1}{%
\isa{\isavar{v}\ {\isasymle}\ {\isadigit{1}}\ {\isasymLongrightarrow}\ {\isasymnot}\ \isaconst{idv{\isacharunderscore}{\kern0pt}prv}\ \isavar{v}\ {\isacharparenleft}{\kern0pt}\isaconst{idv{\isacharunderscore}{\kern0pt}TI}\ \isaconst{idv{\isacharunderscore}{\kern0pt}Lbh}\ {\isacharparenleft}{\kern0pt}\isaconst{idv{\isacharunderscore}{\kern0pt}F{\isadigit{0}}}\ \isaconst{idv{\isacharunderscore}{\kern0pt}Lbh}\ \isaconst{idv{\isacharunderscore}{\kern0pt}Sbh}{\isacharparenright}{\kern0pt}{\isacharparenright}{\kern0pt}}%
}%
\SNIP{SIGA-Paper-Statements:thm:idu-not-descU-0}{%
\isakeywordONE{thm}\isamarkupfalse%
\ idu{\isacharunderscore}{\kern0pt}not{\isacharunderscore}{\kern0pt}descU%
\isanewline%
}%
\SNIP{SIGA-Paper-Statements:thm:idu-not-descU-1}{%
\isa{{\isasymnot}\ \isaconst{idu{\isacharunderscore}{\kern0pt}prv}\ \isaconst{idu{\isacharunderscore}{\kern0pt}DescU}\ {\isasymand}\ {\isasymnot}\ \isaconst{idu{\isacharunderscore}{\kern0pt}prv}\ {\isacharparenleft}{\kern0pt}\isaconst{idv{\isacharunderscore}{\kern0pt}NDS}\ \isaconst{idu{\isacharunderscore}{\kern0pt}RU}\ \isaconst{rga{\isachardot}{\kern0pt}oSeqU}{\isacharparenright}{\kern0pt}}%
}%
\SNIP{SIGA-Paper-Statements:thm:idu-not-TI-U-0}{%
\isakeywordONE{thm}\isamarkupfalse%
\ idu{\isacharunderscore}{\kern0pt}not{\isacharunderscore}{\kern0pt}TI{\isacharunderscore}{\kern0pt}U%
\isanewline%
}%
\SNIP{SIGA-Paper-Statements:thm:idu-not-TI-U-1}{%
\isa{{\isasymnot}\ \isaconst{idu{\isacharunderscore}{\kern0pt}prv}\ {\isacharparenleft}{\kern0pt}\isaconst{idv{\isacharunderscore}{\kern0pt}TI}\ \isaconst{idu{\isacharunderscore}{\kern0pt}RU}\ {\isacharparenleft}{\kern0pt}\isaconst{idv{\isacharunderscore}{\kern0pt}F{\isadigit{0}}}\ \isaconst{idu{\isacharunderscore}{\kern0pt}RU}\ \isaconst{rga{\isachardot}{\kern0pt}oSeqU}{\isacharparenright}{\kern0pt}{\isacharparenright}{\kern0pt}}%
}%
\SNIP{SIGA-Paper-Statements:thm:idv-remark-0}{%
\isakeywordONE{thm}\isamarkupfalse%
\ idv{\isacharunderscore}{\kern0pt}remark%
\isanewline%
}%
\SNIP{SIGA-Paper-Statements:thm:idv-remark-1}{%
\isa{{\isasymlbrakk}\isaconst{idv{\isacharunderscore}{\kern0pt}opwf}\ \isavar{A}{\isacharsemicolon}{\kern0pt}\ \isavar{u}\ {\isasymle}\ \isavar{v}{\isasymrbrakk}\ {\isasymLongrightarrow}\ \isaconst{idv{\isacharunderscore}{\kern0pt}pos}\ \isavar{v}\ {\isacharparenleft}{\kern0pt}\isaconst{idv{\isacharunderscore}{\kern0pt}opinst}\ \isavar{A}\ \isavar{u}\ \isavar{n}{\isacharparenright}{\kern0pt}}%
}%
\SNIP{SIGA-Paper-Statements:thm:idv-D-unf-0}{%
\isakeywordONE{thm}\isamarkupfalse%
\ idv{\isacharunderscore}{\kern0pt}D{\isacharunderscore}{\kern0pt}unf%
\isanewline%
}%
\SNIP{SIGA-Paper-Statements:thm:idv-D-unf-1}{%
\isa{\isaconst{idv{\isacharunderscore}{\kern0pt}D}\ \isavar{v}\ {\isacharequal}{\kern0pt}\ \isaconst{idv{\isacharunderscore}{\kern0pt}Dp}\ \isaconst{idv{\isacharunderscore}{\kern0pt}D}\ {\isacharparenleft}{\kern0pt}{\isasymlambda}\isabound{w}{\isachardot}{\kern0pt}\ \isabound{w}\ {\isacharless}{\kern0pt}\ \isavar{v}{\isacharparenright}{\kern0pt}}%
}%
\SNIP{SIGA-Paper-Statements:thm:idv-cstage-0}{%
\isakeywordONE{thm}\isamarkupfalse%
\ idv{\isacharunderscore}{\kern0pt}cstage%
\isanewline%
}%
\SNIP{SIGA-Paper-Statements:thm:idv-cstage-1}{%
\isa{{\isasymlbrakk}\isaconst{ot{\isacharunderscore}{\kern0pt}T}\ \isavar{u}\ \isavar{a}{\isacharsemicolon}{\kern0pt}\ \isavar{u}\ {\isasymle}\ \isavar{v}{\isasymrbrakk}\ {\isasymLongrightarrow}\ \isaconst{idv{\isacharunderscore}{\kern0pt}D}\ \isavar{v}\ \isavar{a}\ \isavar{m}\ \isavar{{\isasymGamma}}\ {\isacharequal}{\kern0pt}\ \isaconst{idv{\isacharunderscore}{\kern0pt}D}\ \isavar{u}\ \isavar{a}\ \isavar{m}\ \isavar{{\isasymGamma}}}%
}%
\SNIP{SIGA-Paper-Statements:thm:idv-ll-T-0}{%
\isakeywordONE{thm}\isamarkupfalse%
\ idv{\isacharunderscore}{\kern0pt}ll{\isacharunderscore}{\kern0pt}T%
\isanewline%
}%
\SNIP{SIGA-Paper-Statements:thm:idv-ll-T-1}{%
\isa{{\isasymlbrakk}\isaconst{id{\isadigit{1}}g{\isacharunderscore}{\kern0pt}ll}\ \isavar{k}\ \isavar{c}\ \isavar{a}{\isacharsemicolon}{\kern0pt}\ \isaconst{ot{\isacharunderscore}{\kern0pt}T}\ \isavar{u}\ \isavar{a}{\isasymrbrakk}\ {\isasymLongrightarrow}\ \isaconst{ot{\isacharunderscore}{\kern0pt}T}\ \isavar{u}\ \isavar{c}}%
}%
\SNIP{SIGA-Paper-Statements:thm:idv-l41a-0}{%
\isakeywordONE{thm}\isamarkupfalse%
\ idv{\isacharunderscore}{\kern0pt}l{\isadigit{4}}{\isadigit{1}}a%
\isanewline%
}%
\SNIP{SIGA-Paper-Statements:thm:idv-l41a-1}{%
\isa{{\isasymlbrakk}\isaconst{id{\isadigit{1}}g{\isacharunderscore}{\kern0pt}ll}\ {\isacharparenleft}{\kern0pt}\isaconst{idv{\isacharunderscore}{\kern0pt}kG}\ \isavar{{\isasymGamma}}{\isacharparenright}{\kern0pt}\ \isavar{c}\ \isavar{a}{\isacharsemicolon}{\kern0pt}\ \isavar{{\isasymGamma}}\ {\isacharbar}{\kern0pt}{\isasymsubseteq}{\isacharbar}{\kern0pt}\ \isavar{{\isasymDelta}}{\isasymrbrakk}\ {\isasymLongrightarrow}\ \isaconst{id{\isadigit{1}}g{\isacharunderscore}{\kern0pt}ll}\ {\isacharparenleft}{\kern0pt}\isaconst{idv{\isacharunderscore}{\kern0pt}kG}\ \isavar{{\isasymDelta}}{\isacharparenright}{\kern0pt}\ \isavar{c}\ \isavar{a}}%
}%
\SNIP{SIGA-Paper-Statements:thm:idv-l41b-0}{%
\isakeywordONE{thm}\isamarkupfalse%
\ idv{\isacharunderscore}{\kern0pt}l{\isadigit{4}}{\isadigit{1}}b%
\isanewline%
}%
\SNIP{SIGA-Paper-Statements:thm:idv-l41b-1}{%
\isa{\isaconst{idv{\isacharunderscore}{\kern0pt}kG}\ {\isacharparenleft}{\kern0pt}\isaconst{VNNat}\ \isaconst{TZ}\ {\isasymtriangleright}\ \isavar{{\isasymGamma}}{\isacharparenright}{\kern0pt}\ {\isacharequal}{\kern0pt}\ \isaconst{idv{\isacharunderscore}{\kern0pt}kG}\ \isavar{{\isasymGamma}}}%
}%
\SNIP{SIGA-Paper-Statements:thm:idv-l42a-0}{%
\isakeywordONE{thm}\isamarkupfalse%
\ idv{\isacharunderscore}{\kern0pt}l{\isadigit{4}}{\isadigit{2}}a%
\isanewline%
}%
\SNIP{SIGA-Paper-Statements:thm:idv-l42a-1}{%
\isa{{\isasymlbrakk}\isaconst{idv{\isacharunderscore}{\kern0pt}D}\ \isavar{v}\ \isavar{a}\ \isavar{m}\ \isavar{{\isasymGamma}}{\isacharsemicolon}{\kern0pt}\ \isavar{m}\ {\isasymle}\ \isavar{k}{\isacharsemicolon}{\kern0pt}\ \isavar{{\isasymGamma}}\ {\isacharbar}{\kern0pt}{\isasymsubseteq}{\isacharbar}{\kern0pt}\ \isavar{{\isasymDelta}}{\isasymrbrakk}\ {\isasymLongrightarrow}\ \isaconst{idv{\isacharunderscore}{\kern0pt}D}\ \isavar{v}\ \isavar{a}\ \isavar{k}\ \isavar{{\isasymDelta}}}%
}%
\SNIP{SIGA-Paper-Statements:thm:idv-l42b-0}{%
\isakeywordONE{thm}\isamarkupfalse%
\ idv{\isacharunderscore}{\kern0pt}l{\isadigit{4}}{\isadigit{2}}b%
\isanewline%
}%
\SNIP{SIGA-Paper-Statements:thm:idv-l42b-1}{%
\isa{\isaconst{idv{\isacharunderscore}{\kern0pt}D}\ \isavar{v}\ \isavar{a}\ \isavar{m}\ \isavar{{\isasymGamma}}\ {\isasymLongrightarrow}\ \isaconst{idv{\isacharunderscore}{\kern0pt}D}\ \isavar{v}\ {\isacharparenleft}{\kern0pt}\isaconst{id{\isadigit{1}}g{\isacharunderscore}{\kern0pt}add}\ \isavar{c}\ \isavar{a}{\isacharparenright}{\kern0pt}\ \isavar{m}\ \isavar{{\isasymGamma}}}%
}%
\SNIP{SIGA-Paper-Statements:thm:idv-l42c-0}{%
\isakeywordONE{thm}\isamarkupfalse%
\ idv{\isacharunderscore}{\kern0pt}l{\isadigit{4}}{\isadigit{2}}c%
\isanewline%
}%
\SNIP{SIGA-Paper-Statements:thm:idv-l42c-1}{%
\isa{\isaconst{idv{\isacharunderscore}{\kern0pt}D}\ \isavar{v}\ \isavar{a}\ \isavar{m}\ {\isacharparenleft}{\kern0pt}\isaconst{VNNat}\ \isaconst{TZ}\ {\isasymtriangleright}\ \isavar{{\isasymGamma}}{\isacharparenright}{\kern0pt}\ {\isasymLongrightarrow}\ \isaconst{idv{\isacharunderscore}{\kern0pt}D}\ \isavar{v}\ \isavar{a}\ \isavar{m}\ \isavar{{\isasymGamma}}}%
}%
\SNIP{SIGA-Paper-Statements:thm:idv-inv-0}{%
\isakeywordONE{thm}\isamarkupfalse%
\ idv{\isacharunderscore}{\kern0pt}inv%
\isanewline%
}%
\SNIP{SIGA-Paper-Statements:thm:idv-inv-1}{%
\isa{{\isasymlbrakk}\isaconst{idv{\isacharunderscore}{\kern0pt}D}\ \isavar{v}\ \isavar{a}\ \isavar{m}\ {\isacharparenleft}{\kern0pt}\isavar{C}\ {\isasymtriangleright}\ \isavar{{\isasymGamma}}{\isacharparenright}{\kern0pt}{\isacharsemicolon}{\kern0pt}\ \isaconst{idv{\isacharunderscore}{\kern0pt}cpd}\ \isavar{C}{\isacharsemicolon}{\kern0pt}\ {\isasymAnd}\isabound{S}{\isachardot}{\kern0pt}\ \isaconst{idv{\isacharunderscore}{\kern0pt}bas}\ \isabound{S}\ \isavar{C}\ {\isasymLongrightarrow}\ {\isasymexists}\isabound{B}{\isasymin}\isabound{S}{\isachardot}{\kern0pt}\ \isabound{B}\ {\isacharbar}{\kern0pt}{\isasymin}{\isacharbar}{\kern0pt}\ \isavar{X}{\isasymrbrakk}\ {\isasymLongrightarrow}\ \isaconst{idv{\isacharunderscore}{\kern0pt}D}\ \isavar{v}\ \isavar{a}\ \isavar{m}\ {\isacharparenleft}{\kern0pt}\isavar{X}\ {\isacharbar}{\kern0pt}{\isasymunion}{\isacharbar}{\kern0pt}\ \isavar{{\isasymGamma}}{\isacharparenright}{\kern0pt}}%
}%
\SNIP{SIGA-Paper-Statements:thm:idv-l43-and1-0}{%
\isakeywordONE{thm}\isamarkupfalse%
\ idv{\isacharunderscore}{\kern0pt}l{\isadigit{4}}{\isadigit{3}}{\isacharunderscore}{\kern0pt}and{\isadigit{1}}%
\isanewline%
}%
\SNIP{SIGA-Paper-Statements:thm:idv-l43-and1-1}{%
\isa{\isaconst{idv{\isacharunderscore}{\kern0pt}D}\ \isavar{v}\ \isavar{a}\ \isavar{m}\ {\isacharparenleft}{\kern0pt}\isaconst{VAnd}\ \isavar{A{\isadigit{0}}{\isachardot}{\kern0pt}{\isadigit{0}}}\ \isavar{A{\isadigit{1}}{\isachardot}{\kern0pt}{\isadigit{0}}}\ {\isasymtriangleright}\ \isavar{{\isasymGamma}}{\isacharparenright}{\kern0pt}\ {\isasymLongrightarrow}\ \isaconst{idv{\isacharunderscore}{\kern0pt}D}\ \isavar{v}\ \isavar{a}\ \isavar{m}\ {\isacharparenleft}{\kern0pt}\isavar{A{\isadigit{0}}{\isachardot}{\kern0pt}{\isadigit{0}}}\ {\isasymtriangleright}\ \isavar{{\isasymGamma}}{\isacharparenright}{\kern0pt}}%
}%
\SNIP{SIGA-Paper-Statements:thm:idv-l43-and2-0}{%
\isakeywordONE{thm}\isamarkupfalse%
\ idv{\isacharunderscore}{\kern0pt}l{\isadigit{4}}{\isadigit{3}}{\isacharunderscore}{\kern0pt}and{\isadigit{2}}%
\isanewline%
}%
\SNIP{SIGA-Paper-Statements:thm:idv-l43-and2-1}{%
\isa{\isaconst{idv{\isacharunderscore}{\kern0pt}D}\ \isavar{v}\ \isavar{a}\ \isavar{m}\ {\isacharparenleft}{\kern0pt}\isaconst{VAnd}\ \isavar{A{\isadigit{0}}{\isachardot}{\kern0pt}{\isadigit{0}}}\ \isavar{A{\isadigit{1}}{\isachardot}{\kern0pt}{\isadigit{0}}}\ {\isasymtriangleright}\ \isavar{{\isasymGamma}}{\isacharparenright}{\kern0pt}\ {\isasymLongrightarrow}\ \isaconst{idv{\isacharunderscore}{\kern0pt}D}\ \isavar{v}\ \isavar{a}\ \isavar{m}\ {\isacharparenleft}{\kern0pt}\isavar{A{\isadigit{1}}{\isachardot}{\kern0pt}{\isadigit{0}}}\ {\isasymtriangleright}\ \isavar{{\isasymGamma}}{\isacharparenright}{\kern0pt}}%
}%
\SNIP{SIGA-Paper-Statements:thm:idv-l43-all-0}{%
\isakeywordONE{thm}\isamarkupfalse%
\ idv{\isacharunderscore}{\kern0pt}l{\isadigit{4}}{\isadigit{3}}{\isacharunderscore}{\kern0pt}all%
\isanewline%
}%
\SNIP{SIGA-Paper-Statements:thm:idv-l43-all-1}{%
\isa{\isaconst{idv{\isacharunderscore}{\kern0pt}D}\ \isavar{v}\ \isavar{a}\ \isavar{m}\ {\isacharparenleft}{\kern0pt}\isaconst{VAll}\ \isavar{B}\ {\isasymtriangleright}\ \isavar{{\isasymGamma}}{\isacharparenright}{\kern0pt}\ {\isasymLongrightarrow}\ \isaconst{idv{\isacharunderscore}{\kern0pt}D}\ \isavar{v}\ \isavar{a}\ \isavar{m}\ {\isacharparenleft}{\kern0pt}\isaconst{idv{\isacharunderscore}{\kern0pt}inst}\ {\isacharparenleft}{\kern0pt}\isaconst{id{\isadigit{1}}{\isacharunderscore}{\kern0pt}num}\ \isavar{n}{\isacharparenright}{\kern0pt}\ \isavar{B}\ {\isasymtriangleright}\ \isavar{{\isasymGamma}}{\isacharparenright}{\kern0pt}}%
}%
\SNIP{SIGA-Paper-Statements:thm:idv-l43-Pl-0}{%
\isakeywordONE{thm}\isamarkupfalse%
\ idv{\isacharunderscore}{\kern0pt}l{\isadigit{4}}{\isadigit{3}}{\isacharunderscore}{\kern0pt}Pl%
\isanewline%
}%
\SNIP{SIGA-Paper-Statements:thm:idv-l43-Pl-1}{%
\isa{{\isasymlbrakk}\isavar{j}\ {\isacharless}{\kern0pt}\ \isavar{u}{\isacharsemicolon}{\kern0pt}\ \isaconst{idv{\isacharunderscore}{\kern0pt}D}\ \isavar{v}\ \isavar{a}\ \isavar{m}\ {\isacharparenleft}{\kern0pt}\isaconst{VPl}\ \isavar{B}\ {\isacharparenleft}{\kern0pt}\isaconst{id{\isadigit{1}}{\isacharunderscore}{\kern0pt}num}\ \isavar{u}{\isacharparenright}{\kern0pt}\ {\isacharparenleft}{\kern0pt}\isaconst{id{\isadigit{1}}{\isacharunderscore}{\kern0pt}num}\ \isavar{j}{\isacharparenright}{\kern0pt}\ {\isacharparenleft}{\kern0pt}\isaconst{id{\isadigit{1}}{\isacharunderscore}{\kern0pt}num}\ \isavar{n}{\isacharparenright}{\kern0pt}\ {\isasymtriangleright}\ \isavar{{\isasymGamma}}{\isacharparenright}{\kern0pt}{\isasymrbrakk}\ {\isasymLongrightarrow}\ \isaconst{idv{\isacharunderscore}{\kern0pt}D}\ \isavar{v}\ \isavar{a}\ \isavar{m}\ {\isacharparenleft}{\kern0pt}\isaconst{VPA}\ \isavar{B}\ {\isacharparenleft}{\kern0pt}\isaconst{id{\isadigit{1}}{\isacharunderscore}{\kern0pt}num}\ \isavar{j}{\isacharparenright}{\kern0pt}\ {\isacharparenleft}{\kern0pt}\isaconst{id{\isadigit{1}}{\isacharunderscore}{\kern0pt}num}\ \isavar{n}{\isacharparenright}{\kern0pt}\ {\isasymtriangleright}\ \isavar{{\isasymGamma}}{\isacharparenright}{\kern0pt}}%
}%
\SNIP{SIGA-Paper-Statements:thm:idv-l43-NPl-0}{%
\isakeywordONE{thm}\isamarkupfalse%
\ idv{\isacharunderscore}{\kern0pt}l{\isadigit{4}}{\isadigit{3}}{\isacharunderscore}{\kern0pt}NPl%
\isanewline%
}%
\SNIP{SIGA-Paper-Statements:thm:idv-l43-NPl-1}{%
\isa{{\isasymlbrakk}\isavar{j}\ {\isacharless}{\kern0pt}\ \isavar{u}{\isacharsemicolon}{\kern0pt}\ \isaconst{idv{\isacharunderscore}{\kern0pt}D}\ \isavar{v}\ \isavar{a}\ \isavar{m}\ {\isacharparenleft}{\kern0pt}\isaconst{VNPl}\ \isavar{B}\ {\isacharparenleft}{\kern0pt}\isaconst{id{\isadigit{1}}{\isacharunderscore}{\kern0pt}num}\ \isavar{u}{\isacharparenright}{\kern0pt}\ {\isacharparenleft}{\kern0pt}\isaconst{id{\isadigit{1}}{\isacharunderscore}{\kern0pt}num}\ \isavar{j}{\isacharparenright}{\kern0pt}\ {\isacharparenleft}{\kern0pt}\isaconst{id{\isadigit{1}}{\isacharunderscore}{\kern0pt}num}\ \isavar{n}{\isacharparenright}{\kern0pt}\ {\isasymtriangleright}\ \isavar{{\isasymGamma}}{\isacharparenright}{\kern0pt}{\isasymrbrakk}\ {\isasymLongrightarrow}\ \isaconst{idv{\isacharunderscore}{\kern0pt}D}\ \isavar{v}\ \isavar{a}\ \isavar{m}\ {\isacharparenleft}{\kern0pt}\isaconst{VNPA}\ \isavar{B}\ {\isacharparenleft}{\kern0pt}\isaconst{id{\isadigit{1}}{\isacharunderscore}{\kern0pt}num}\ \isavar{j}{\isacharparenright}{\kern0pt}\ {\isacharparenleft}{\kern0pt}\isaconst{id{\isadigit{1}}{\isacharunderscore}{\kern0pt}num}\ \isavar{n}{\isacharparenright}{\kern0pt}\ {\isasymtriangleright}\ \isavar{{\isasymGamma}}{\isacharparenright}{\kern0pt}}%
}%
\SNIP{SIGA-Paper-Statements:thm:idv-inv-or-0}{%
\isakeywordONE{thm}\isamarkupfalse%
\ idv{\isacharunderscore}{\kern0pt}inv{\isacharunderscore}{\kern0pt}or%
\isanewline%
}%
\SNIP{SIGA-Paper-Statements:thm:idv-inv-or-1}{%
\isa{\isaconst{idv{\isacharunderscore}{\kern0pt}D}\ \isavar{v}\ \isavar{a}\ \isavar{m}\ {\isacharparenleft}{\kern0pt}\isaconst{VOr}\ \isavar{A}\ \isavar{B}\ {\isasymtriangleright}\ \isavar{{\isasymGamma}}{\isacharparenright}{\kern0pt}\ {\isasymLongrightarrow}\ \isaconst{idv{\isacharunderscore}{\kern0pt}D}\ \isavar{v}\ \isavar{a}\ \isavar{m}\ {\isacharparenleft}{\kern0pt}\isavar{A}\ {\isasymtriangleright}\ \isavar{B}\ {\isasymtriangleright}\ \isavar{{\isasymGamma}}{\isacharparenright}{\kern0pt}}%
}%
\SNIP{SIGA-Paper-Statements:thm:idv-l44-0}{%
\isakeywordONE{thm}\isamarkupfalse%
\ idv{\isacharunderscore}{\kern0pt}l{\isadigit{4}}{\isadigit{4}}%
\isanewline%
}%
\SNIP{SIGA-Paper-Statements:thm:idv-l44-1}{%
\isa{{\isasymlbrakk}\isaconst{idv{\isacharunderscore}{\kern0pt}red}\ \isavar{C}{\isacharsemicolon}{\kern0pt}\ \isaconst{idv{\isacharunderscore}{\kern0pt}cl}\ {\isadigit{0}}\ \isavar{C}{\isacharsemicolon}{\kern0pt}\ \isaconst{idv{\isacharunderscore}{\kern0pt}len}\ \isavar{C}\ {\isasymle}\ \isavar{m}{\isacharsemicolon}{\kern0pt}\ \isaconst{idv{\isacharunderscore}{\kern0pt}D}\ \isavar{v}\ \isavar{a}\ \isavar{m}\ {\isacharparenleft}{\kern0pt}\isaconst{idv{\isacharunderscore}{\kern0pt}neg}\ \isavar{C}\ {\isasymtriangleright}\ \isavar{{\isasymGamma}{\isadigit{0}}{\isachardot}{\kern0pt}{\isadigit{0}}}{\isacharparenright}{\kern0pt}{\isacharsemicolon}{\kern0pt}\ \isaconst{idv{\isacharunderscore}{\kern0pt}D}\ \isavar{v}\ \isavar{b}\ \isavar{m}\ {\isacharparenleft}{\kern0pt}\isavar{C}\ {\isasymtriangleright}\ \isavar{{\isasymGamma}}{\isacharparenright}{\kern0pt}{\isasymrbrakk}\ {\isasymLongrightarrow}\ \isaconst{idv{\isacharunderscore}{\kern0pt}D}\ \isavar{v}\ {\isacharparenleft}{\kern0pt}\isaconst{id{\isadigit{1}}g{\isacharunderscore}{\kern0pt}add}\ \isavar{a}\ \isavar{b}{\isacharparenright}{\kern0pt}\ \isavar{m}\ {\isacharparenleft}{\kern0pt}\isavar{{\isasymGamma}{\isadigit{0}}{\isachardot}{\kern0pt}{\isadigit{0}}}\ {\isacharbar}{\kern0pt}{\isasymunion}{\isacharbar}{\kern0pt}\ \isavar{{\isasymGamma}}{\isacharparenright}{\kern0pt}}%
}%
\SNIP{SIGA-Paper-Statements:thm:idv-l45-0}{%
\isakeywordONE{thm}\isamarkupfalse%
\ idv{\isacharunderscore}{\kern0pt}l{\isadigit{4}}{\isadigit{5}}%
\isanewline%
}%
\SNIP{SIGA-Paper-Statements:thm:idv-l45-1}{%
\isa{{\isasymlbrakk}\isaconst{idv{\isacharunderscore}{\kern0pt}D}\ \isavar{v}\ \isavar{a}\ {\isacharparenleft}{\kern0pt}\isaconst{Suc}\ \isavar{m}{\isacharparenright}{\kern0pt}\ \isavar{{\isasymGamma}}{\isacharsemicolon}{\kern0pt}\ \isaconst{ot{\isacharunderscore}{\kern0pt}T}\ \isavar{{\isasymrho}}\ \isavar{a}{\isacharsemicolon}{\kern0pt}\ {\isadigit{0}}\ {\isacharless}{\kern0pt}\ \isavar{m}{\isasymrbrakk}\ {\isasymLongrightarrow}\ \isaconst{idv{\isacharunderscore}{\kern0pt}D}\ \isavar{v}\ {\isacharparenleft}{\kern0pt}\isaconst{OP}\ \isavar{{\isasymrho}}\ \isavar{a}\ \isaconst{OZ}{\isacharparenright}{\kern0pt}\ \isavar{m}\ \isavar{{\isasymGamma}}}%
}%
\SNIP{SIGA-Paper-Statements:thm:idv-l45-it-0}{%
\isakeywordONE{thm}\isamarkupfalse%
\ idv{\isacharunderscore}{\kern0pt}l{\isadigit{4}}{\isadigit{5}}{\isacharunderscore}{\kern0pt}it%
\isanewline%
}%
\SNIP{SIGA-Paper-Statements:thm:idv-l45-it-1}{%
\isa{{\isasymlbrakk}\isaconst{idv{\isacharunderscore}{\kern0pt}D}\ \isavar{v}\ {\isacharparenleft}{\kern0pt}\isaconst{b{\isadigit{8}}{\isadigit{7}}c{\isacharunderscore}{\kern0pt}D}\ \isavar{{\isasymrho}}\ \isavar{j}\ \isaconst{OZ}{\isacharparenright}{\kern0pt}\ {\isacharparenleft}{\kern0pt}\isavar{m}\ {\isacharplus}{\kern0pt}\ \isavar{i}{\isacharparenright}{\kern0pt}\ \isavar{{\isasymGamma}}{\isacharsemicolon}{\kern0pt}\ {\isadigit{0}}\ {\isacharless}{\kern0pt}\ \isavar{m}{\isasymrbrakk}\ {\isasymLongrightarrow}\ \isaconst{idv{\isacharunderscore}{\kern0pt}D}\ \isavar{v}\ {\isacharparenleft}{\kern0pt}\isaconst{b{\isadigit{8}}{\isadigit{7}}c{\isacharunderscore}{\kern0pt}D}\ \isavar{{\isasymrho}}\ {\isacharparenleft}{\kern0pt}\isavar{j}\ {\isacharplus}{\kern0pt}\ \isavar{i}{\isacharparenright}{\kern0pt}\ \isaconst{OZ}{\isacharparenright}{\kern0pt}\ \isavar{m}\ \isavar{{\isasymGamma}}}%
}%
\SNIP{SIGA-Paper-Statements:thm:idv-l46-0}{%
\isakeywordONE{thm}\isamarkupfalse%
\ idv{\isacharunderscore}{\kern0pt}l{\isadigit{4}}{\isadigit{6}}%
\isanewline%
}%
\SNIP{SIGA-Paper-Statements:thm:idv-l46-1}{%
\isa{{\isasymlbrakk}\isaconst{idv{\isacharunderscore}{\kern0pt}D}\ \isavar{{\isasymnu}}\ \isavar{a}\ {\isadigit{1}}\ \isavar{{\isasymGamma}}{\isacharsemicolon}{\kern0pt}\ {\isasymforall}\isabound{B}{\isacharbar}{\kern0pt}{\isasymin}{\isacharbar}{\kern0pt}\isavar{{\isasymGamma}}{\isachardot}{\kern0pt}\ \isaconst{idv{\isacharunderscore}{\kern0pt}cl}\ {\isadigit{0}}\ \isabound{B}\ {\isasymand}\ \isaconst{idv{\isacharunderscore}{\kern0pt}pos}\ \isavar{v}\ \isabound{B}{\isasymrbrakk}\ {\isasymLongrightarrow}\ \isaconst{idv{\isacharunderscore}{\kern0pt}D}\ \isavar{{\isasymnu}}\ {\isacharparenleft}{\kern0pt}\isaconst{OP}\ \isavar{v}\ \isavar{a}\ \isaconst{OZ}{\isacharparenright}{\kern0pt}\ {\isadigit{1}}\ \isavar{{\isasymGamma}}}%
}%
\SNIP{SIGA-Paper-Statements:thm:idv-prl-step-0}{%
\isakeywordONE{thm}\isamarkupfalse%
\ idv{\isacharunderscore}{\kern0pt}prl{\isacharunderscore}{\kern0pt}step%
\isanewline%
}%
\SNIP{SIGA-Paper-Statements:thm:idv-prl-step-1}{%
\isa{{\isasymlbrakk}\isaconst{idv{\isacharunderscore}{\kern0pt}D}\ \isavar{{\isasymnu}}\ {\isacharparenleft}{\kern0pt}\isaconst{OP}\ \isavar{v}\ \isavar{a}\ \isaconst{OZ}{\isacharparenright}{\kern0pt}\ \isavar{m}\ {\isacharparenleft}{\kern0pt}\isaconst{VAnd}\ {\isacharparenleft}{\kern0pt}\isaconst{VNat}\ {\isacharparenleft}{\kern0pt}\isaconst{id{\isadigit{1}}{\isacharunderscore}{\kern0pt}num}\ \isavar{n}{\isacharparenright}{\kern0pt}{\isacharparenright}{\kern0pt}\ {\isacharparenleft}{\kern0pt}\isaconst{idv{\isacharunderscore}{\kern0pt}opinst}\ \isavar{A}\ \isavar{u}\ \isavar{n}{\isacharparenright}{\kern0pt}\ {\isasymtriangleright}\ \isavar{{\isasymGamma}}{\isacharparenright}{\kern0pt}{\isacharsemicolon}{\kern0pt}\ \isaconst{VPA}\ \isavar{A}\ {\isacharparenleft}{\kern0pt}\isaconst{id{\isadigit{1}}{\isacharunderscore}{\kern0pt}num}\ \isavar{u}{\isacharparenright}{\kern0pt}\ {\isacharparenleft}{\kern0pt}\isaconst{id{\isadigit{1}}{\isacharunderscore}{\kern0pt}num}\ \isavar{n}{\isacharparenright}{\kern0pt}\ {\isacharbar}{\kern0pt}{\isasymin}{\isacharbar}{\kern0pt}\ \isavar{{\isasymGamma}}{\isacharsemicolon}{\kern0pt}\ \isaconst{idv{\isacharunderscore}{\kern0pt}opwf}\ \isavar{A}{\isasymrbrakk}\ {\isasymLongrightarrow}\ \isaconst{idv{\isacharunderscore}{\kern0pt}D}\ \isavar{{\isasymnu}}\ {\isacharparenleft}{\kern0pt}\isaconst{OP}\ \isavar{v}\ {\isacharparenleft}{\kern0pt}\isaconst{id{\isadigit{1}}g{\isacharunderscore}{\kern0pt}add}\ \isavar{a}\ {\isacharparenleft}{\kern0pt}\isaconst{b{\isadigit{8}}{\isadigit{7}}{\isacharunderscore}{\kern0pt}num}\ {\isadigit{3}}{\isacharparenright}{\kern0pt}{\isacharparenright}{\kern0pt}\ \isaconst{OZ}{\isacharparenright}{\kern0pt}\ \isavar{m}\ \isavar{{\isasymGamma}}}%
}%
\SNIP{SIGA-Paper-Statements:thm:idv-l46-ctrl-0}{%
\isakeywordONE{thm}\isamarkupfalse%
\ idv{\isacharunderscore}{\kern0pt}l{\isadigit{4}}{\isadigit{6}}{\isacharunderscore}{\kern0pt}ctrl%
\isanewline%
}%
\SNIP{SIGA-Paper-Statements:thm:idv-l46-ctrl-1}{%
\isa{\isaconst{idv{\isacharunderscore}{\kern0pt}D}\ {\isadigit{2}}\ {\isacharparenleft}{\kern0pt}\isaconst{OP}\ {\isadigit{2}}\ \isaconst{OZ}\ \isaconst{OZ}{\isacharparenright}{\kern0pt}\ {\isadigit{1}}\ {\isacharbraceleft}{\kern0pt}{\isacharbar}{\kern0pt}\isaconst{VNat}\ \isaconst{TZ}{\isacharbar}{\kern0pt}{\isacharbraceright}{\kern0pt}\ {\isasymand}\ \isaconst{idv{\isacharunderscore}{\kern0pt}D}\ {\isadigit{2}}\ {\isacharparenleft}{\kern0pt}\isaconst{OP}\ {\isadigit{2}}\ {\isacharparenleft}{\kern0pt}\isaconst{OP}\ {\isadigit{2}}\ \isaconst{OZ}\ \isaconst{OZ}{\isacharparenright}{\kern0pt}\ \isaconst{OZ}{\isacharparenright}{\kern0pt}\ {\isadigit{1}}\ {\isacharbraceleft}{\kern0pt}{\isacharbar}{\kern0pt}\isaconst{VNat}\ \isaconst{TZ}{\isacharbar}{\kern0pt}{\isacharbraceright}{\kern0pt}\ {\isasymand}\ \isaconst{idv{\isacharunderscore}{\kern0pt}D}\ {\isadigit{2}}\ {\isacharparenleft}{\kern0pt}\isaconst{OP}\ {\isadigit{0}}\ {\isacharparenleft}{\kern0pt}\isaconst{OP}\ {\isadigit{2}}\ \isaconst{OZ}\ \isaconst{OZ}{\isacharparenright}{\kern0pt}\ \isaconst{OZ}{\isacharparenright}{\kern0pt}\ {\isadigit{1}}\ {\isacharbraceleft}{\kern0pt}{\isacharbar}{\kern0pt}\isaconst{VNat}\ \isaconst{TZ}{\isacharbar}{\kern0pt}{\isacharbraceright}{\kern0pt}}%
}%
\SNIP{SIGA-Paper-Statements:thm:idv-l47-0}{%
\isakeywordONE{thm}\isamarkupfalse%
\ idv{\isacharunderscore}{\kern0pt}l{\isadigit{4}}{\isadigit{7}}%
\isanewline%
}%
\SNIP{SIGA-Paper-Statements:thm:idv-l47-1}{%
\isa{{\isasymlbrakk}\isaconst{idv{\isacharunderscore}{\kern0pt}D}\ \isavar{{\isasymnu}}\ \isavar{a}\ {\isadigit{1}}\ {\isacharparenleft}{\kern0pt}\isaconst{fset{\isacharunderscore}{\kern0pt}of{\isacharunderscore}{\kern0pt}list}\ {\isacharparenleft}{\kern0pt}\isaconst{map}\ {\isacharparenleft}{\kern0pt}{\isasymlambda}\isabound{i}{\isachardot}{\kern0pt}\ \isaconst{VNNat}\ {\isacharparenleft}{\kern0pt}\isaconst{id{\isadigit{1}}{\isacharunderscore}{\kern0pt}num}\ \isabound{i}{\isacharparenright}{\kern0pt}{\isacharparenright}{\kern0pt}\ \isavar{is}{\isacharparenright}{\kern0pt}\ {\isacharbar}{\kern0pt}{\isasymunion}{\isacharbar}{\kern0pt}\ \isavar{{\isasymGamma}}{\isacharparenright}{\kern0pt}{\isacharsemicolon}{\kern0pt}\ {\isasymforall}\isabound{A}{\isacharbar}{\kern0pt}{\isasymin}{\isacharbar}{\kern0pt}\isavar{{\isasymGamma}}{\isachardot}{\kern0pt}\ \isaconst{idv{\isacharunderscore}{\kern0pt}LNp}\ \isabound{A}\ {\isasymand}\ \isaconst{idv{\isacharunderscore}{\kern0pt}cl}\ {\isadigit{0}}\ \isabound{A}{\isacharsemicolon}{\kern0pt}\ {\isadigit{2}}\ {\isasymle}\ \isavar{n}{\isacharsemicolon}{\kern0pt}\ {\isasymforall}\isabound{i}{\isasymin}\isaconst{set}\ \isavar{is}{\isachardot}{\kern0pt}\ {\isadigit{3}}\ {\isacharasterisk}{\kern0pt}\ \isabound{i}\ {\isasymle}\ \isavar{n}{\isasymrbrakk}\ {\isasymLongrightarrow}\ \isaconst{idv{\isacharunderscore}{\kern0pt}modk}\ \isavar{{\isasymGamma}}\ {\isacharparenleft}{\kern0pt}\isaconst{b{\isadigit{8}}{\isadigit{7}}c{\isacharunderscore}{\kern0pt}H}\ {\isacharparenleft}{\kern0pt}\isaconst{OP}\ {\isadigit{0}}\ \isavar{a}\ \isaconst{OZ}{\isacharparenright}{\kern0pt}\ \isavar{n}{\isacharparenright}{\kern0pt}}%
}%
\SNIP{SIGA-Paper-Statements:thm:idv-l48-0}{%
\isakeywordONE{thm}\isamarkupfalse%
\ idv{\isacharunderscore}{\kern0pt}l{\isadigit{4}}{\isadigit{8}}%
\isanewline%
}%
\SNIP{SIGA-Paper-Statements:thm:idv-l48-1}{%
\isa{{\isasymlbrakk}\isaconst{idv{\isacharunderscore}{\kern0pt}D}\ \isavar{{\isasymnu}}\ {\isacharparenleft}{\kern0pt}\isaconst{b{\isadigit{8}}{\isadigit{7}}c{\isacharunderscore}{\kern0pt}D}\ \isavar{v}\ \isavar{m}\ \isaconst{OZ}{\isacharparenright}{\kern0pt}\ {\isadigit{1}}\ {\isacharbraceleft}{\kern0pt}{\isacharbar}{\kern0pt}\isaconst{idv{\isacharunderscore}{\kern0pt}rN}\ {\isacharparenleft}{\kern0pt}\isaconst{VAll}\ {\isacharparenleft}{\kern0pt}\isaconst{VEx}\ \isavar{{\isasymphi}}{\isacharparenright}{\kern0pt}{\isacharparenright}{\kern0pt}{\isacharbar}{\kern0pt}{\isacharbraceright}{\kern0pt}{\isacharsemicolon}{\kern0pt}\ \isavar{m}\ {\isasymnoteq}\ {\isadigit{0}}{\isacharsemicolon}{\kern0pt}\ \isaconst{idv{\isacharunderscore}{\kern0pt}sig{\isadigit{1}}}\ \isavar{{\isasymphi}}{\isacharsemicolon}{\kern0pt}\ \isaconst{idv{\isacharunderscore}{\kern0pt}cl}\ {\isadigit{2}}\ \isavar{{\isasymphi}}{\isasymrbrakk}\ {\isasymLongrightarrow}\ {\isasymexists}\isabound{p}{\isachardot}{\kern0pt}\ {\isasymforall}\isabound{n}{\isasymge}\isabound{p}{\isachardot}{\kern0pt}\ {\isasymexists}\isabound{k}{\isacharless}{\kern0pt}\isaconst{b{\isadigit{8}}{\isadigit{7}}c{\isacharunderscore}{\kern0pt}H}\ {\isacharparenleft}{\kern0pt}\isaconst{b{\isadigit{8}}{\isadigit{7}}c{\isacharunderscore}{\kern0pt}c}\ \isavar{v}\ \isabound{n}{\isacharparenright}{\kern0pt}\ {\isadigit{1}}{\isachardot}{\kern0pt}\ \isaconst{idv{\isacharunderscore}{\kern0pt}true}\ {\isacharparenleft}{\kern0pt}\isaconst{idv{\isacharunderscore}{\kern0pt}inst}\ {\isacharparenleft}{\kern0pt}\isaconst{id{\isadigit{1}}{\isacharunderscore}{\kern0pt}num}\ \isabound{n}{\isacharparenright}{\kern0pt}\ {\isacharparenleft}{\kern0pt}\isaconst{idv{\isacharunderscore}{\kern0pt}inst}\ {\isacharparenleft}{\kern0pt}\isaconst{id{\isadigit{1}}{\isacharunderscore}{\kern0pt}num}\ \isabound{k}{\isacharparenright}{\kern0pt}\ \isavar{{\isasymphi}}{\isacharparenright}{\kern0pt}{\isacharparenright}{\kern0pt}}%
}%
\SNIP{SIGA-Paper-Statements:thm:idv-l47-gen-0}{%
\isakeywordONE{thm}\isamarkupfalse%
\ idv{\isacharunderscore}{\kern0pt}l{\isadigit{4}}{\isadigit{7}}{\isacharunderscore}{\kern0pt}gen%
\isanewline%
}%
\SNIP{SIGA-Paper-Statements:thm:idv-l47-gen-1}{%
\isa{{\isasymlbrakk}\isaconst{idv{\isacharunderscore}{\kern0pt}Dp}\ \isaconst{idv{\isacharunderscore}{\kern0pt}D}\ {\isacharparenleft}{\kern0pt}{\isasymlambda}\isabound{w}{\isachardot}{\kern0pt}\ \isabound{w}\ {\isacharless}{\kern0pt}\ \isavar{{\isasymnu}}{\isacharparenright}{\kern0pt}\ \isavar{a}\ \isavar{m}\ \isavar{{\isasymTheta}}{\isacharsemicolon}{\kern0pt}\ \isavar{m}\ {\isacharequal}{\kern0pt}\ {\isadigit{1}}{\isacharsemicolon}{\kern0pt}\ \isavar{{\isasymTheta}}\ {\isacharequal}{\kern0pt}\ \isavar{I}\ {\isacharbar}{\kern0pt}{\isasymunion}{\isacharbar}{\kern0pt}\ \isavar{{\isasymGamma}}{\isacharsemicolon}{\kern0pt}\ \isaconst{idv{\isacharunderscore}{\kern0pt}negs}\ \isavar{I}\ \isavar{n}{\isacharsemicolon}{\kern0pt}\ \isaconst{idv{\isacharunderscore}{\kern0pt}Lp}\ \isavar{{\isasymGamma}}{\isacharsemicolon}{\kern0pt}\ {\isadigit{2}}\ {\isasymle}\ \isavar{n}{\isasymrbrakk}\ {\isasymLongrightarrow}\ \isaconst{idv{\isacharunderscore}{\kern0pt}modk}\ \isavar{{\isasymGamma}}\ {\isacharparenleft}{\kern0pt}\isaconst{b{\isadigit{8}}{\isadigit{7}}c{\isacharunderscore}{\kern0pt}H}\ {\isacharparenleft}{\kern0pt}\isaconst{OP}\ {\isadigit{0}}\ \isavar{a}\ \isaconst{OZ}{\isacharparenright}{\kern0pt}\ \isavar{n}{\isacharparenright}{\kern0pt}}%
}%
\SNIP{SIGA-Paper-Statements:thm:idv-l49a-0}{%
\isakeywordONE{thm}\isamarkupfalse%
\ idv{\isacharunderscore}{\kern0pt}l{\isadigit{4}}{\isadigit{9}}a%
\isanewline%
}%
\SNIP{SIGA-Paper-Statements:thm:idv-l49a-1}{%
\isa{\isaconst{id{\isadigit{1}}g{\isacharunderscore}{\kern0pt}ll}\ {\isadigit{1}}\ {\isacharparenleft}{\kern0pt}\isaconst{idv{\isacharunderscore}{\kern0pt}kb}\ \isavar{{\isasymnu}}\ \isavar{k}{\isacharparenright}{\kern0pt}\ {\isacharparenleft}{\kern0pt}\isaconst{idv{\isacharunderscore}{\kern0pt}kb}\ \isavar{{\isasymnu}}\ {\isacharparenleft}{\kern0pt}\isaconst{Suc}\ \isavar{k}{\isacharparenright}{\kern0pt}{\isacharparenright}{\kern0pt}}%
}%
\SNIP{SIGA-Paper-Statements:thm:idv-l49b-0}{%
\isakeywordONE{thm}\isamarkupfalse%
\ idv{\isacharunderscore}{\kern0pt}l{\isadigit{4}}{\isadigit{9}}b%
\isanewline%
}%
\SNIP{SIGA-Paper-Statements:thm:idv-l49b-1}{%
\isa{\isaconst{idv{\isacharunderscore}{\kern0pt}arr}\ {\isadigit{6}}\ {\isacharparenleft}{\kern0pt}\isaconst{idv{\isacharunderscore}{\kern0pt}kb}\ \isavar{{\isasymnu}}\ \isavar{k}{\isacharparenright}{\kern0pt}\ {\isacharparenleft}{\kern0pt}\isaconst{idv{\isacharunderscore}{\kern0pt}kb}\ \isavar{{\isasymnu}}\ {\isacharparenleft}{\kern0pt}\isaconst{Suc}\ \isavar{k}{\isacharparenright}{\kern0pt}{\isacharparenright}{\kern0pt}}%
}%
\SNIP{SIGA-Paper-Statements:thm:idv-l410-0}{%
\isakeywordONE{thm}\isamarkupfalse%
\ idv{\isacharunderscore}{\kern0pt}l{\isadigit{4}}{\isadigit{1}}{\isadigit{0}}%
\isanewline%
}%
\SNIP{SIGA-Paper-Statements:thm:idv-l410-1}{%
\isa{\isaconst{idv{\isacharunderscore}{\kern0pt}cl}\ {\isadigit{0}}\ \isavar{A}\ {\isasymLongrightarrow}\ \isaconst{idv{\isacharunderscore}{\kern0pt}D}\ \isavar{{\isasymnu}}\ {\isacharparenleft}{\kern0pt}\isaconst{idv{\isacharunderscore}{\kern0pt}kb}\ \isavar{{\isasymnu}}\ {\isacharparenleft}{\kern0pt}\isaconst{idv{\isacharunderscore}{\kern0pt}len}\ \isavar{A}{\isacharparenright}{\kern0pt}{\isacharparenright}{\kern0pt}\ {\isadigit{0}}\ {\isacharbraceleft}{\kern0pt}{\isacharbar}{\kern0pt}\isaconst{idv{\isacharunderscore}{\kern0pt}neg}\ \isavar{A}{\isacharcomma}{\kern0pt}\ \isavar{A}{\isacharbar}{\kern0pt}{\isacharbraceright}{\kern0pt}}%
}%
\SNIP{SIGA-Paper-Statements:thm:idv-l411-0}{%
\isakeywordONE{thm}\isamarkupfalse%
\ idv{\isacharunderscore}{\kern0pt}l{\isadigit{4}}{\isadigit{1}}{\isadigit{1}}%
\isanewline%
}%
\SNIP{SIGA-Paper-Statements:thm:idv-l411-1}{%
\isa{\isaconst{idv{\isacharunderscore}{\kern0pt}cl}\ {\isadigit{1}}\ \isavar{F}\ {\isasymLongrightarrow}\ \isaconst{idv{\isacharunderscore}{\kern0pt}D}\ \isavar{{\isasymnu}}\ {\isacharparenleft}{\kern0pt}\isaconst{id{\isadigit{1}}g{\isacharunderscore}{\kern0pt}add}\ {\isacharparenleft}{\kern0pt}\isaconst{idv{\isacharunderscore}{\kern0pt}kb}\ \isavar{{\isasymnu}}\ {\isacharparenleft}{\kern0pt}\isaconst{idv{\isacharunderscore}{\kern0pt}len}\ \isavar{F}{\isacharparenright}{\kern0pt}{\isacharparenright}{\kern0pt}\ {\isacharparenleft}{\kern0pt}\isaconst{OP}\ {\isadigit{0}}\ \isaconst{ot{\isacharunderscore}{\kern0pt}one}\ \isaconst{OZ}{\isacharparenright}{\kern0pt}{\isacharparenright}{\kern0pt}\ {\isadigit{0}}\ {\isacharbraceleft}{\kern0pt}{\isacharbar}{\kern0pt}\isaconst{idv{\isacharunderscore}{\kern0pt}neg}\ {\isacharparenleft}{\kern0pt}\isaconst{idv{\isacharunderscore}{\kern0pt}inst}\ \isaconst{TZ}\ \isavar{F}{\isacharparenright}{\kern0pt}{\isacharcomma}{\kern0pt}\ \isaconst{idv{\isacharunderscore}{\kern0pt}neg}\ {\isacharparenleft}{\kern0pt}\isaconst{idv{\isacharunderscore}{\kern0pt}Gs}\ \isavar{F}{\isacharparenright}{\kern0pt}{\isacharcomma}{\kern0pt}\ \isaconst{VNNat}\ {\isacharparenleft}{\kern0pt}\isaconst{id{\isadigit{1}}{\isacharunderscore}{\kern0pt}num}\ \isavar{n}{\isacharparenright}{\kern0pt}{\isacharcomma}{\kern0pt}\ \isaconst{idv{\isacharunderscore}{\kern0pt}inst}\ {\isacharparenleft}{\kern0pt}\isaconst{id{\isadigit{1}}{\isacharunderscore}{\kern0pt}num}\ \isavar{n}{\isacharparenright}{\kern0pt}\ \isavar{F}{\isacharbar}{\kern0pt}{\isacharbraceright}{\kern0pt}}%
}%
\SNIP{SIGA-Paper-Statements:thm:idv-l410-Pl-0}{%
\isakeywordONE{thm}\isamarkupfalse%
\ idv{\isacharunderscore}{\kern0pt}l{\isadigit{4}}{\isadigit{1}}{\isadigit{0}}{\isacharunderscore}{\kern0pt}Pl%
\isanewline%
}%
\SNIP{SIGA-Paper-Statements:thm:idv-l410-Pl-1}{%
\isa{\isavar{j}\ {\isacharless}{\kern0pt}\ \isavar{u}\ {\isasymLongrightarrow}\ \isaconst{idv{\isacharunderscore}{\kern0pt}D}\ \isavar{{\isasymnu}}\ {\isacharparenleft}{\kern0pt}\isaconst{idv{\isacharunderscore}{\kern0pt}kb}\ \isavar{{\isasymnu}}\ {\isadigit{2}}{\isacharparenright}{\kern0pt}\ \isavar{m}\ {\isacharbraceleft}{\kern0pt}{\isacharbar}{\kern0pt}\isaconst{VNPl}\ \isavar{B}\ {\isacharparenleft}{\kern0pt}\isaconst{id{\isadigit{1}}{\isacharunderscore}{\kern0pt}num}\ \isavar{u}{\isacharparenright}{\kern0pt}\ {\isacharparenleft}{\kern0pt}\isaconst{id{\isadigit{1}}{\isacharunderscore}{\kern0pt}num}\ \isavar{j}{\isacharparenright}{\kern0pt}\ {\isacharparenleft}{\kern0pt}\isaconst{id{\isadigit{1}}{\isacharunderscore}{\kern0pt}num}\ \isavar{n}{\isacharparenright}{\kern0pt}{\isacharcomma}{\kern0pt}\ \isaconst{VPl}\ \isavar{B}\ {\isacharparenleft}{\kern0pt}\isaconst{id{\isadigit{1}}{\isacharunderscore}{\kern0pt}num}\ \isavar{u}{\isacharparenright}{\kern0pt}\ {\isacharparenleft}{\kern0pt}\isaconst{id{\isadigit{1}}{\isacharunderscore}{\kern0pt}num}\ \isavar{j}{\isacharparenright}{\kern0pt}\ {\isacharparenleft}{\kern0pt}\isaconst{id{\isadigit{1}}{\isacharunderscore}{\kern0pt}num}\ \isavar{n}{\isacharparenright}{\kern0pt}{\isacharbar}{\kern0pt}{\isacharbraceright}{\kern0pt}}%
}%
\SNIP{SIGA-Paper-Statements:thm:idv-l412-0}{%
\isakeywordONE{thm}\isamarkupfalse%
\ idv{\isacharunderscore}{\kern0pt}l{\isadigit{4}}{\isadigit{1}}{\isadigit{2}}%
\isanewline%
}%
\SNIP{SIGA-Paper-Statements:thm:idv-l412-1}{%
\isa{{\isasymlbrakk}\isaconst{idv{\isacharunderscore}{\kern0pt}D}\ \isavar{u}\ \isavar{a}\ {\isadigit{1}}\ {\isacharparenleft}{\kern0pt}\isaconst{VPA}\ \isavar{A}\ {\isacharparenleft}{\kern0pt}\isaconst{id{\isadigit{1}}{\isacharunderscore}{\kern0pt}num}\ \isavar{u}{\isacharparenright}{\kern0pt}\ {\isacharparenleft}{\kern0pt}\isaconst{id{\isadigit{1}}{\isacharunderscore}{\kern0pt}num}\ \isavar{n}{\isacharparenright}{\kern0pt}\ {\isasymtriangleright}\ \isavar{{\isasymDelta}}{\isacharparenright}{\kern0pt}{\isacharsemicolon}{\kern0pt}\ {\isasymforall}\isabound{B}{\isacharbar}{\kern0pt}{\isasymin}{\isacharbar}{\kern0pt}\isavar{{\isasymDelta}}{\isachardot}{\kern0pt}\ \isaconst{idv{\isacharunderscore}{\kern0pt}pos}\ \isavar{u}\ \isabound{B}{\isacharsemicolon}{\kern0pt}\ \isaconst{idv{\isacharunderscore}{\kern0pt}cl}\ {\isadigit{1}}\ \isavar{F}{\isacharsemicolon}{\kern0pt}\ \isavar{u}\ {\isasymle}\ \isavar{{\isasymnu}}{\isasymrbrakk}\ {\isasymLongrightarrow}\ \isaconst{idv{\isacharunderscore}{\kern0pt}D}\ \isavar{{\isasymnu}}\ {\isacharparenleft}{\kern0pt}\isaconst{id{\isadigit{1}}g{\isacharunderscore}{\kern0pt}add}\ {\isacharparenleft}{\kern0pt}\isaconst{idv{\isacharunderscore}{\kern0pt}kb}\ \isavar{{\isasymnu}}\ {\isacharparenleft}{\kern0pt}\isaconst{idv{\isacharunderscore}{\kern0pt}len}\ \isavar{F}{\isacharparenright}{\kern0pt}{\isacharparenright}{\kern0pt}\ \isavar{a}{\isacharparenright}{\kern0pt}\ {\isadigit{1}}\ {\isacharparenleft}{\kern0pt}\isaconst{idv{\isacharunderscore}{\kern0pt}neg}\ {\isacharparenleft}{\kern0pt}\isaconst{idv{\isacharunderscore}{\kern0pt}G}\ \isavar{A}\ \isavar{u}\ \isavar{F}{\isacharparenright}{\kern0pt}\ {\isasymtriangleright}\ \isaconst{idv{\isacharunderscore}{\kern0pt}inst}\ {\isacharparenleft}{\kern0pt}\isaconst{id{\isadigit{1}}{\isacharunderscore}{\kern0pt}num}\ \isavar{n}{\isacharparenright}{\kern0pt}\ \isavar{F}\ {\isasymtriangleright}\ \isavar{{\isasymDelta}}{\isacharparenright}{\kern0pt}}%
}%
\SNIP{SIGA-Paper-Statements:thm:idv-l412-prop-0}{%
\isakeywordONE{thm}\isamarkupfalse%
\ idv{\isacharunderscore}{\kern0pt}l{\isadigit{4}}{\isadigit{1}}{\isadigit{2}}{\isacharunderscore}{\kern0pt}prop%
\isanewline%
}%
\SNIP{SIGA-Paper-Statements:thm:idv-l412-prop-1}{%
\isa{{\isasymlbrakk}\isaconst{idv{\isacharunderscore}{\kern0pt}D}\ \isavar{u}\ \isavar{a}\ {\isadigit{1}}\ {\isacharparenleft}{\kern0pt}\isavar{{\isasymGamma}{\isadigit{0}}{\isachardot}{\kern0pt}{\isadigit{0}}}\ {\isacharbar}{\kern0pt}{\isasymunion}{\isacharbar}{\kern0pt}\ \isavar{{\isasymGamma}}{\isacharparenright}{\kern0pt}{\isacharsemicolon}{\kern0pt}\ {\isasymforall}\isabound{B}{\isacharbar}{\kern0pt}{\isasymin}{\isacharbar}{\kern0pt}\isavar{{\isasymGamma}{\isadigit{0}}{\isachardot}{\kern0pt}{\isadigit{0}}}\ {\isacharbar}{\kern0pt}{\isasymunion}{\isacharbar}{\kern0pt}\ \isavar{{\isasymGamma}}{\isachardot}{\kern0pt}\ \isaconst{idv{\isacharunderscore}{\kern0pt}pos}\ \isavar{u}\ \isabound{B}{\isacharsemicolon}{\kern0pt}\ \isaconst{idv{\isacharunderscore}{\kern0pt}cl}\ {\isadigit{1}}\ \isavar{F}{\isacharsemicolon}{\kern0pt}\ \isavar{u}\ {\isasymle}\ \isavar{{\isasymnu}}{\isasymrbrakk}\ {\isasymLongrightarrow}\ \isaconst{idv{\isacharunderscore}{\kern0pt}D}\ \isavar{{\isasymnu}}\ {\isacharparenleft}{\kern0pt}\isaconst{id{\isadigit{1}}g{\isacharunderscore}{\kern0pt}add}\ {\isacharparenleft}{\kern0pt}\isaconst{idv{\isacharunderscore}{\kern0pt}kb}\ \isavar{{\isasymnu}}\ {\isacharparenleft}{\kern0pt}\isaconst{idv{\isacharunderscore}{\kern0pt}len}\ \isavar{F}{\isacharparenright}{\kern0pt}{\isacharparenright}{\kern0pt}\ \isavar{a}{\isacharparenright}{\kern0pt}\ {\isadigit{1}}\ {\isacharparenleft}{\kern0pt}\isavar{{\isasymGamma}{\isadigit{0}}{\isachardot}{\kern0pt}{\isadigit{0}}}\ {\isacharbar}{\kern0pt}{\isasymunion}{\isacharbar}{\kern0pt}\ {\isacharparenleft}{\kern0pt}\isaconst{idv{\isacharunderscore}{\kern0pt}neg}\ {\isacharparenleft}{\kern0pt}\isaconst{idv{\isacharunderscore}{\kern0pt}G}\ \isavar{A}\ \isavar{u}\ \isavar{F}{\isacharparenright}{\kern0pt}\ {\isasymtriangleright}\ \isaconst{idv{\isacharunderscore}{\kern0pt}star}\ \isavar{A}\ \isavar{u}\ \isavar{F}\ {\isacharbar}{\kern0pt}{\isacharbackquote}{\kern0pt}{\isacharbar}{\kern0pt}\ \isavar{{\isasymGamma}}{\isacharparenright}{\kern0pt}{\isacharparenright}{\kern0pt}}%
}%
\SNIP{SIGA-Paper-Statements:thm:idv-l412-gen-0}{%
\isakeywordONE{thm}\isamarkupfalse%
\ idv{\isacharunderscore}{\kern0pt}l{\isadigit{4}}{\isadigit{1}}{\isadigit{2}}{\isacharunderscore}{\kern0pt}gen%
\isanewline%
}%
\SNIP{SIGA-Paper-Statements:thm:idv-l412-gen-1}{%
\isa{{\isasymlbrakk}\isaconst{idv{\isacharunderscore}{\kern0pt}Dp}\ \isaconst{idv{\isacharunderscore}{\kern0pt}D}\ {\isacharparenleft}{\kern0pt}{\isasymlambda}\isabound{w}{\isachardot}{\kern0pt}\ \isabound{w}\ {\isacharless}{\kern0pt}\ \isavar{u}{\isacharparenright}{\kern0pt}\ \isavar{a}\ \isavar{m}\ \isavar{{\isasymTheta}}{\isacharsemicolon}{\kern0pt}\ \isavar{m}\ {\isacharequal}{\kern0pt}\ {\isadigit{1}}{\isacharsemicolon}{\kern0pt}\ \isavar{{\isasymTheta}}\ {\isacharequal}{\kern0pt}\ \isavar{{\isasymGamma}{\isadigit{0}}{\isachardot}{\kern0pt}{\isadigit{0}}}\ {\isacharbar}{\kern0pt}{\isasymunion}{\isacharbar}{\kern0pt}\ \isavar{{\isasymGamma}}{\isacharsemicolon}{\kern0pt}\ {\isasymforall}\isabound{B}{\isacharbar}{\kern0pt}{\isasymin}{\isacharbar}{\kern0pt}\isavar{{\isasymTheta}}{\isachardot}{\kern0pt}\ \isaconst{idv{\isacharunderscore}{\kern0pt}pos}\ \isavar{u}\ \isabound{B}{\isacharsemicolon}{\kern0pt}\ \isaconst{idv{\isacharunderscore}{\kern0pt}cl}\ {\isadigit{1}}\ \isavar{F}{\isacharsemicolon}{\kern0pt}\ \isavar{u}\ {\isasymle}\ \isavar{{\isasymnu}}{\isasymrbrakk}\ {\isasymLongrightarrow}\ \isaconst{idv{\isacharunderscore}{\kern0pt}D}\ \isavar{{\isasymnu}}\ {\isacharparenleft}{\kern0pt}\isaconst{id{\isadigit{1}}g{\isacharunderscore}{\kern0pt}add}\ {\isacharparenleft}{\kern0pt}\isaconst{idv{\isacharunderscore}{\kern0pt}kb}\ \isavar{{\isasymnu}}\ {\isacharparenleft}{\kern0pt}\isaconst{idv{\isacharunderscore}{\kern0pt}len}\ \isavar{F}{\isacharparenright}{\kern0pt}{\isacharparenright}{\kern0pt}\ \isavar{a}{\isacharparenright}{\kern0pt}\ {\isadigit{1}}\ {\isacharparenleft}{\kern0pt}\isavar{{\isasymGamma}{\isadigit{0}}{\isachardot}{\kern0pt}{\isadigit{0}}}\ {\isacharbar}{\kern0pt}{\isasymunion}{\isacharbar}{\kern0pt}\ {\isacharparenleft}{\kern0pt}\isaconst{idv{\isacharunderscore}{\kern0pt}neg}\ {\isacharparenleft}{\kern0pt}\isaconst{idv{\isacharunderscore}{\kern0pt}G}\ \isavar{Aop}\ \isavar{u}\ \isavar{F}{\isacharparenright}{\kern0pt}\ {\isasymtriangleright}\ \isaconst{idv{\isacharunderscore}{\kern0pt}star}\ \isavar{Aop}\ \isavar{u}\ \isavar{F}\ {\isacharbar}{\kern0pt}{\isacharbackquote}{\kern0pt}{\isacharbar}{\kern0pt}\ \isavar{{\isasymGamma}}{\isacharparenright}{\kern0pt}{\isacharparenright}{\kern0pt}}%
}%
\SNIP{SIGA-Paper-Statements:thm:idv-G-inst-0}{%
\isakeywordONE{thm}\isamarkupfalse%
\ idv{\isacharunderscore}{\kern0pt}G{\isacharunderscore}{\kern0pt}inst%
\isanewline%
}%
\SNIP{SIGA-Paper-Statements:thm:idv-G-inst-1}{%
\isa{{\isasymlbrakk}\isaconst{idv{\isacharunderscore}{\kern0pt}opwf}\ \isavar{A}{\isacharsemicolon}{\kern0pt}\ \isaconst{idv{\isacharunderscore}{\kern0pt}cl}\ {\isadigit{1}}\ \isavar{F}{\isasymrbrakk}\ {\isasymLongrightarrow}\ \isaconst{idv{\isacharunderscore}{\kern0pt}inst}\ {\isacharparenleft}{\kern0pt}\isaconst{id{\isadigit{1}}{\isacharunderscore}{\kern0pt}num}\ \isavar{j}{\isacharparenright}{\kern0pt}\ {\isacharparenleft}{\kern0pt}\isaconst{VAnd}\ {\isacharparenleft}{\kern0pt}\isaconst{VNat}\ {\isacharparenleft}{\kern0pt}\isaconst{TV}\ {\isadigit{0}}{\isacharparenright}{\kern0pt}{\isacharparenright}{\kern0pt}\ {\isacharparenleft}{\kern0pt}\isaconst{VAnd}\ {\isacharparenleft}{\kern0pt}\isaconst{idv{\isacharunderscore}{\kern0pt}star}\ \isavar{A}\ \isavar{u}\ \isavar{F}\ {\isacharparenleft}{\kern0pt}\isaconst{idv{\isacharunderscore}{\kern0pt}opinstV}\ \isavar{A}\ \isavar{u}{\isacharparenright}{\kern0pt}{\isacharparenright}{\kern0pt}\ {\isacharparenleft}{\kern0pt}\isaconst{idv{\isacharunderscore}{\kern0pt}neg}\ \isavar{F}{\isacharparenright}{\kern0pt}{\isacharparenright}{\kern0pt}{\isacharparenright}{\kern0pt}\ {\isacharequal}{\kern0pt}\ \isaconst{VAnd}\ {\isacharparenleft}{\kern0pt}\isaconst{VNat}\ {\isacharparenleft}{\kern0pt}\isaconst{id{\isadigit{1}}{\isacharunderscore}{\kern0pt}num}\ \isavar{j}{\isacharparenright}{\kern0pt}{\isacharparenright}{\kern0pt}\ {\isacharparenleft}{\kern0pt}\isaconst{VAnd}\ {\isacharparenleft}{\kern0pt}\isaconst{idv{\isacharunderscore}{\kern0pt}star}\ \isavar{A}\ \isavar{u}\ \isavar{F}\ {\isacharparenleft}{\kern0pt}\isaconst{idv{\isacharunderscore}{\kern0pt}opinst}\ \isavar{A}\ \isavar{u}\ \isavar{j}{\isacharparenright}{\kern0pt}{\isacharparenright}{\kern0pt}\ {\isacharparenleft}{\kern0pt}\isaconst{idv{\isacharunderscore}{\kern0pt}neg}\ {\isacharparenleft}{\kern0pt}\isaconst{idv{\isacharunderscore}{\kern0pt}inst}\ {\isacharparenleft}{\kern0pt}\isaconst{id{\isadigit{1}}{\isacharunderscore}{\kern0pt}num}\ \isavar{j}{\isacharparenright}{\kern0pt}\ \isavar{F}{\isacharparenright}{\kern0pt}{\isacharparenright}{\kern0pt}{\isacharparenright}{\kern0pt}}%
}%
\SNIP{SIGA-Paper-Statements:thm:idv-kG-star-0}{%
\isakeywordONE{thm}\isamarkupfalse%
\ idv{\isacharunderscore}{\kern0pt}kG{\isacharunderscore}{\kern0pt}star%
\isanewline%
}%
\SNIP{SIGA-Paper-Statements:thm:idv-kG-star-1}{%
\isa{\isaconst{idv{\isacharunderscore}{\kern0pt}kG}\ {\isacharparenleft}{\kern0pt}\isavar{{\isasymGamma}{\isadigit{0}}{\isachardot}{\kern0pt}{\isadigit{0}}}\ {\isacharbar}{\kern0pt}{\isasymunion}{\isacharbar}{\kern0pt}\ \isavar{{\isasymGamma}}{\isacharparenright}{\kern0pt}\ {\isasymle}\ \isaconst{idv{\isacharunderscore}{\kern0pt}kG}\ {\isacharparenleft}{\kern0pt}\isavar{{\isasymGamma}{\isadigit{0}}{\isachardot}{\kern0pt}{\isadigit{0}}}\ {\isacharbar}{\kern0pt}{\isasymunion}{\isacharbar}{\kern0pt}\ {\isacharparenleft}{\kern0pt}\isavar{X}\ {\isasymtriangleright}\ \isaconst{idv{\isacharunderscore}{\kern0pt}star}\ \isavar{A}\ \isavar{u}\ \isavar{F}\ {\isacharbar}{\kern0pt}{\isacharbackquote}{\kern0pt}{\isacharbar}{\kern0pt}\ \isavar{{\isasymGamma}}{\isacharparenright}{\kern0pt}{\isacharparenright}{\kern0pt}}%
}%
\SNIP{SIGA-Paper-Statements:thm:idv-l413-0}{%
\isakeywordONE{thm}\isamarkupfalse%
\ idv{\isacharunderscore}{\kern0pt}l{\isadigit{4}}{\isadigit{1}}{\isadigit{3}}%
\isanewline%
}%
\SNIP{SIGA-Paper-Statements:thm:idv-l413-1}{%
\isa{{\isasymlbrakk}\isaconst{idv{\isacharunderscore}{\kern0pt}cl}\ {\isadigit{1}}\ \isavar{F}{\isacharsemicolon}{\kern0pt}\ \isavar{u}\ {\isacharless}{\kern0pt}\ \isavar{{\isasymnu}}{\isasymrbrakk}\ {\isasymLongrightarrow}\ \isaconst{idv{\isacharunderscore}{\kern0pt}D}\ \isavar{{\isasymnu}}\ {\isacharparenleft}{\kern0pt}\isaconst{id{\isadigit{1}}g{\isacharunderscore}{\kern0pt}add}\ {\isacharparenleft}{\kern0pt}\isaconst{idv{\isacharunderscore}{\kern0pt}kb}\ \isavar{{\isasymnu}}\ {\isacharparenleft}{\kern0pt}\isaconst{idv{\isacharunderscore}{\kern0pt}len}\ \isavar{F}{\isacharparenright}{\kern0pt}{\isacharparenright}{\kern0pt}\ {\isacharparenleft}{\kern0pt}\isaconst{ot{\isacharunderscore}{\kern0pt}Om}\ \isavar{u}{\isacharparenright}{\kern0pt}{\isacharparenright}{\kern0pt}\ {\isadigit{1}}\ {\isacharbraceleft}{\kern0pt}{\isacharbar}{\kern0pt}\isaconst{idv{\isacharunderscore}{\kern0pt}neg}\ {\isacharparenleft}{\kern0pt}\isaconst{idv{\isacharunderscore}{\kern0pt}G}\ \isavar{A}\ \isavar{u}\ \isavar{F}{\isacharparenright}{\kern0pt}{\isacharcomma}{\kern0pt}\ \isaconst{VNPA}\ \isavar{A}\ {\isacharparenleft}{\kern0pt}\isaconst{id{\isadigit{1}}{\isacharunderscore}{\kern0pt}num}\ \isavar{u}{\isacharparenright}{\kern0pt}\ {\isacharparenleft}{\kern0pt}\isaconst{id{\isadigit{1}}{\isacharunderscore}{\kern0pt}num}\ \isavar{n}{\isacharparenright}{\kern0pt}{\isacharcomma}{\kern0pt}\ \isaconst{idv{\isacharunderscore}{\kern0pt}inst}\ {\isacharparenleft}{\kern0pt}\isaconst{id{\isadigit{1}}{\isacharunderscore}{\kern0pt}num}\ \isavar{n}{\isacharparenright}{\kern0pt}\ \isavar{F}{\isacharbar}{\kern0pt}{\isacharbraceright}{\kern0pt}}%
}%
\SNIP{SIGA-Paper-Statements:thm:idv-l413-ctrl-0}{%
\isakeywordONE{thm}\isamarkupfalse%
\ idv{\isacharunderscore}{\kern0pt}l{\isadigit{4}}{\isadigit{1}}{\isadigit{3}}{\isacharunderscore}{\kern0pt}ctrl%
\isanewline%
}%
\SNIP{SIGA-Paper-Statements:thm:idv-l413-ctrl-1}{%
\isa{\isaconst{idv{\isacharunderscore}{\kern0pt}D}\ {\isadigit{2}}\ {\isacharparenleft}{\kern0pt}\isaconst{id{\isadigit{1}}g{\isacharunderscore}{\kern0pt}add}\ {\isacharparenleft}{\kern0pt}\isaconst{idv{\isacharunderscore}{\kern0pt}kb}\ {\isadigit{2}}\ {\isadigit{0}}{\isacharparenright}{\kern0pt}\ {\isacharparenleft}{\kern0pt}\isaconst{OP}\ {\isadigit{2}}\ \isaconst{OZ}\ \isaconst{OZ}{\isacharparenright}{\kern0pt}{\isacharparenright}{\kern0pt}\ {\isadigit{1}}\ {\isacharbraceleft}{\kern0pt}{\isacharbar}{\kern0pt}\isaconst{idv{\isacharunderscore}{\kern0pt}neg}\ {\isacharparenleft}{\kern0pt}\isaconst{idv{\isacharunderscore}{\kern0pt}G}\ {\isacharparenleft}{\kern0pt}\isaconst{QX}\ {\isacharparenleft}{\kern0pt}\isaconst{TV}\ {\isadigit{0}}{\isacharparenright}{\kern0pt}{\isacharparenright}{\kern0pt}\ {\isadigit{1}}\ {\isacharparenleft}{\kern0pt}\isaconst{VNat}\ {\isacharparenleft}{\kern0pt}\isaconst{TV}\ {\isadigit{0}}{\isacharparenright}{\kern0pt}{\isacharparenright}{\kern0pt}{\isacharparenright}{\kern0pt}{\isacharcomma}{\kern0pt}\ \isaconst{VNPA}\ {\isacharparenleft}{\kern0pt}\isaconst{QX}\ {\isacharparenleft}{\kern0pt}\isaconst{TV}\ {\isadigit{0}}{\isacharparenright}{\kern0pt}{\isacharparenright}{\kern0pt}\ {\isacharparenleft}{\kern0pt}\isaconst{id{\isadigit{1}}{\isacharunderscore}{\kern0pt}num}\ {\isadigit{1}}{\isacharparenright}{\kern0pt}\ {\isacharparenleft}{\kern0pt}\isaconst{id{\isadigit{1}}{\isacharunderscore}{\kern0pt}num}\ {\isadigit{5}}{\isacharparenright}{\kern0pt}{\isacharcomma}{\kern0pt}\ \isaconst{VNat}\ {\isacharparenleft}{\kern0pt}\isaconst{id{\isadigit{1}}{\isacharunderscore}{\kern0pt}num}\ {\isadigit{5}}{\isacharparenright}{\kern0pt}{\isacharbar}{\kern0pt}{\isacharbraceright}{\kern0pt}}%
}%
\SNIP{SIGA-Paper-Statements:thm:idv-ax-sent-0}{%
\isakeywordONE{thm}\isamarkupfalse%
\ idv{\isacharunderscore}{\kern0pt}ax{\isacharunderscore}{\kern0pt}sent%
\isanewline%
}%
\SNIP{SIGA-Paper-Statements:thm:idv-ax-sent-1}{%
\isa{\isaconst{idv{\isacharunderscore}{\kern0pt}ax}\ \isavar{v}\ \isavar{B}\ {\isasymLongrightarrow}\ \isaconst{idv{\isacharunderscore}{\kern0pt}cl}\ {\isadigit{0}}\ \isavar{B}}%
}%
\SNIP{SIGA-Paper-Statements:thm:idv-ax-LID-0}{%
\isakeywordONE{thm}\isamarkupfalse%
\ idv{\isacharunderscore}{\kern0pt}ax{\isacharunderscore}{\kern0pt}LID%
\isanewline%
}%
\SNIP{SIGA-Paper-Statements:thm:idv-ax-LID-1}{%
\isa{\isaconst{idv{\isacharunderscore}{\kern0pt}ax}\ \isavar{v}\ \isavar{B}\ {\isasymLongrightarrow}\ \isaconst{idv{\isacharunderscore}{\kern0pt}LID}\ \isavar{B}}%
}%
\SNIP{SIGA-Paper-Statements:thm:idv-prv-ax-0}{%
\isakeywordONE{thm}\isamarkupfalse%
\ idv{\isacharunderscore}{\kern0pt}prv{\isacharunderscore}{\kern0pt}ax%
\isanewline%
}%
\SNIP{SIGA-Paper-Statements:thm:idv-prv-ax-1}{%
\isa{\isaconst{idv{\isacharunderscore}{\kern0pt}ax}\ \isavar{v}\ \isavar{B}\ {\isasymLongrightarrow}\ \isaconst{idv{\isacharunderscore}{\kern0pt}prv}\ \isavar{v}\ \isavar{B}}%
}%
\SNIP{SIGA-Paper-Statements:thm:idv-prv-cuts-0}{%
\isakeywordONE{thm}\isamarkupfalse%
\ idv{\isacharunderscore}{\kern0pt}prv{\isacharunderscore}{\kern0pt}cuts%
\isanewline%
}%
\SNIP{SIGA-Paper-Statements:thm:idv-prv-cuts-1}{%
\isa{{\isasymlbrakk}{\isasymforall}\isabound{B}{\isasymin}\isaconst{set}\ \isavar{Bs}{\isachardot}{\kern0pt}\ \isaconst{idv{\isacharunderscore}{\kern0pt}prv}\ \isavar{v}\ \isabound{B}{\isacharsemicolon}{\kern0pt}\ \isaconst{idv{\isacharunderscore}{\kern0pt}cl}\ {\isadigit{0}}\ \isavar{A}{\isacharsemicolon}{\kern0pt}\ \isaconst{idv{\isacharunderscore}{\kern0pt}LID}\ \isavar{A}{\isacharsemicolon}{\kern0pt}\ {\isasymforall}\isabound{C}{\isasymin}\isaconst{set}\ \isavar{Cs}{\isachardot}{\kern0pt}\ \isaconst{idv{\isacharunderscore}{\kern0pt}ax}\ \isavar{v}\ \isabound{C}{\isacharsemicolon}{\kern0pt}\ \isaconst{idv{\isacharunderscore}{\kern0pt}pl{\isadigit{1}}}\ {\isacharparenleft}{\kern0pt}\isavar{A}\ {\isasymtriangleright}\ \isaconst{fset{\isacharunderscore}{\kern0pt}of{\isacharunderscore}{\kern0pt}list}\ {\isacharparenleft}{\kern0pt}\isaconst{map}\ \isaconst{idv{\isacharunderscore}{\kern0pt}neg}\ {\isacharparenleft}{\kern0pt}\isavar{Bs}\ {\isacharat}{\kern0pt}\ \isavar{Cs}{\isacharparenright}{\kern0pt}{\isacharparenright}{\kern0pt}{\isacharparenright}{\kern0pt}{\isasymrbrakk}\ {\isasymLongrightarrow}\ \isaconst{idv{\isacharunderscore}{\kern0pt}prv}\ \isavar{v}\ \isavar{A}}%
}%
\SNIP{SIGA-Paper-Statements:thm:idv-prv-mp-0}{%
\isakeywordONE{thm}\isamarkupfalse%
\ idv{\isacharunderscore}{\kern0pt}prv{\isacharunderscore}{\kern0pt}mp%
\isanewline%
}%
\SNIP{SIGA-Paper-Statements:thm:idv-prv-mp-1}{%
\isa{{\isasymlbrakk}\isaconst{idv{\isacharunderscore}{\kern0pt}prv}\ \isavar{v}\ \isavar{B}{\isacharsemicolon}{\kern0pt}\ \isaconst{idv{\isacharunderscore}{\kern0pt}cl}\ {\isadigit{0}}\ \isavar{A}{\isacharsemicolon}{\kern0pt}\ \isaconst{idv{\isacharunderscore}{\kern0pt}LID}\ \isavar{A}{\isacharsemicolon}{\kern0pt}\ {\isasymforall}\isabound{C}{\isasymin}\isaconst{set}\ \isavar{Cs}{\isachardot}{\kern0pt}\ \isaconst{idv{\isacharunderscore}{\kern0pt}ax}\ \isavar{v}\ \isabound{C}{\isacharsemicolon}{\kern0pt}\ \isaconst{idv{\isacharunderscore}{\kern0pt}pl{\isadigit{1}}}\ {\isacharparenleft}{\kern0pt}\isavar{A}\ {\isasymtriangleright}\ \isaconst{idv{\isacharunderscore}{\kern0pt}neg}\ \isavar{B}\ {\isasymtriangleright}\ \isaconst{fset{\isacharunderscore}{\kern0pt}of{\isacharunderscore}{\kern0pt}list}\ {\isacharparenleft}{\kern0pt}\isaconst{map}\ \isaconst{idv{\isacharunderscore}{\kern0pt}neg}\ \isavar{Cs}{\isacharparenright}{\kern0pt}{\isacharparenright}{\kern0pt}{\isasymrbrakk}\ {\isasymLongrightarrow}\ \isaconst{idv{\isacharunderscore}{\kern0pt}prv}\ \isavar{v}\ \isavar{A}}%
}%
\SNIP{SIGA-Paper-Statements:thm:idv-prop2-0}{%
\isakeywordONE{thm}\isamarkupfalse%
\ idv{\isacharunderscore}{\kern0pt}prop{\isadigit{2}}%
\isanewline%
}%
\SNIP{SIGA-Paper-Statements:thm:idv-prop2-1}{%
\isa{\isaconst{idv{\isacharunderscore}{\kern0pt}pl{\isadigit{1}}}\ \isavar{{\isasymGamma}}\ {\isasymLongrightarrow}\ {\isasymexists}\isabound{k}\ \isabound{M}{\isachardot}{\kern0pt}\ {\isasymforall}\isabound{d}\ \isabound{{\isasymsigma}}{\isachardot}{\kern0pt}\ {\isacharparenleft}{\kern0pt}{\isasymforall}\isabound{B}{\isacharbar}{\kern0pt}{\isasymin}{\isacharbar}{\kern0pt}\isavar{{\isasymGamma}}{\isachardot}{\kern0pt}\ \isaconst{idv{\isacharunderscore}{\kern0pt}cl}\ \isabound{d}\ \isabound{B}{\isacharparenright}{\kern0pt}\ {\isasymlongrightarrow}\ \isaconst{idv{\isacharunderscore}{\kern0pt}D}\ \isavar{{\isasymnu}}\ {\isacharparenleft}{\kern0pt}\isaconst{idv{\isacharunderscore}{\kern0pt}kb}\ \isavar{{\isasymnu}}\ \isabound{k}{\isacharparenright}{\kern0pt}\ \isabound{M}\ {\isacharparenleft}{\kern0pt}\isaconst{idv{\isacharunderscore}{\kern0pt}Nd}\ \isabound{d}\ \isabound{{\isasymsigma}}\ {\isacharbar}{\kern0pt}{\isasymunion}{\isacharbar}{\kern0pt}\ \isaconst{idv{\isacharunderscore}{\kern0pt}rcl}\ \isabound{{\isasymsigma}}\ {\isacharbar}{\kern0pt}{\isacharbackquote}{\kern0pt}{\isacharbar}{\kern0pt}\ \isavar{{\isasymGamma}}{\isacharparenright}{\kern0pt}}%
}%
\SNIP{SIGA-Paper-Statements:thm:idv-prop2-sent-0}{%
\isakeywordONE{thm}\isamarkupfalse%
\ idv{\isacharunderscore}{\kern0pt}prop{\isadigit{2}}{\isacharunderscore}{\kern0pt}sent%
\isanewline%
}%
\SNIP{SIGA-Paper-Statements:thm:idv-prop2-sent-1}{%
\isa{{\isasymlbrakk}\isaconst{idv{\isacharunderscore}{\kern0pt}pl{\isadigit{1}}}\ \isavar{{\isasymGamma}}{\isacharsemicolon}{\kern0pt}\ {\isasymforall}\isabound{B}{\isacharbar}{\kern0pt}{\isasymin}{\isacharbar}{\kern0pt}\isavar{{\isasymGamma}}{\isachardot}{\kern0pt}\ \isaconst{idv{\isacharunderscore}{\kern0pt}cl}\ {\isadigit{0}}\ \isabound{B}{\isasymrbrakk}\ {\isasymLongrightarrow}\ {\isasymexists}\isabound{k}\ \isabound{M}{\isachardot}{\kern0pt}\ \isaconst{idv{\isacharunderscore}{\kern0pt}D}\ \isavar{{\isasymnu}}\ {\isacharparenleft}{\kern0pt}\isaconst{idv{\isacharunderscore}{\kern0pt}kb}\ \isavar{{\isasymnu}}\ \isabound{k}{\isacharparenright}{\kern0pt}\ \isabound{M}\ {\isacharparenleft}{\kern0pt}\isaconst{idv{\isacharunderscore}{\kern0pt}rN}\ {\isacharbar}{\kern0pt}{\isacharbackquote}{\kern0pt}{\isacharbar}{\kern0pt}\ \isavar{{\isasymGamma}}{\isacharparenright}{\kern0pt}}%
}%
\SNIP{SIGA-Paper-Statements:thm:idv-rm0-0}{%
\isakeywordONE{thm}\isamarkupfalse%
\ idv{\isacharunderscore}{\kern0pt}rm{\isadigit{0}}%
\isanewline%
}%
\SNIP{SIGA-Paper-Statements:thm:idv-rm0-1}{%
\isa{\isaconst{idv{\isacharunderscore}{\kern0pt}D}\ \isavar{{\isasymnu}}\ \isavar{a}\ \isavar{m}\ {\isacharparenleft}{\kern0pt}\isaconst{VNNat}\ \isaconst{TZ}\ {\isasymtriangleright}\ \isavar{{\isasymGamma}}{\isacharparenright}{\kern0pt}\ {\isasymLongrightarrow}\ \isaconst{idv{\isacharunderscore}{\kern0pt}D}\ \isavar{{\isasymnu}}\ \isavar{a}\ \isavar{m}\ \isavar{{\isasymGamma}}}%
}%
\SNIP{SIGA-Paper-Statements:thm:idv-prop1-0}{%
\isakeywordONE{thm}\isamarkupfalse%
\ idv{\isacharunderscore}{\kern0pt}prop{\isadigit{1}}%
\isanewline%
}%
\SNIP{SIGA-Paper-Statements:thm:idv-prop1-1}{%
\isa{{\isasymlbrakk}\isaconst{idv{\isacharunderscore}{\kern0pt}ax}\ \isavar{v}\ \isavar{B}{\isacharsemicolon}{\kern0pt}\ \isavar{v}\ {\isasymle}\ \isavar{{\isasymnu}}{\isasymrbrakk}\ {\isasymLongrightarrow}\ {\isasymexists}\isabound{k}{\isachardot}{\kern0pt}\ \isaconst{idv{\isacharunderscore}{\kern0pt}D}\ \isavar{{\isasymnu}}\ {\isacharparenleft}{\kern0pt}\isaconst{idv{\isacharunderscore}{\kern0pt}kb}\ \isavar{{\isasymnu}}\ \isabound{k}{\isacharparenright}{\kern0pt}\ {\isadigit{1}}\ {\isacharbraceleft}{\kern0pt}{\isacharbar}{\kern0pt}\isaconst{idv{\isacharunderscore}{\kern0pt}rN}\ \isavar{B}{\isacharbar}{\kern0pt}{\isacharbraceright}{\kern0pt}}%
}%
\SNIP{SIGA-Paper-Statements:thm:idv-allc-kb-0}{%
\isakeywordONE{thm}\isamarkupfalse%
\ idv{\isacharunderscore}{\kern0pt}allc{\isacharunderscore}{\kern0pt}kb%
\isanewline%
}%
\SNIP{SIGA-Paper-Statements:thm:idv-allc-kb-1}{%
\isa{{\isasymlbrakk}\isaconst{idv{\isacharunderscore}{\kern0pt}cl}\ \isavar{m}\ \isavar{B}{\isacharsemicolon}{\kern0pt}\ {\isasymforall}\isabound{{\isasymsigma}}{\isachardot}{\kern0pt}\ \isaconst{idv{\isacharunderscore}{\kern0pt}D}\ \isavar{{\isasymnu}}\ {\isacharparenleft}{\kern0pt}\isaconst{idv{\isacharunderscore}{\kern0pt}kb}\ \isavar{{\isasymnu}}\ \isavar{K}{\isacharparenright}{\kern0pt}\ \isavar{M}\ {\isacharbraceleft}{\kern0pt}{\isacharbar}{\kern0pt}\isaconst{idv{\isacharunderscore}{\kern0pt}rcl}\ \isabound{{\isasymsigma}}\ \isavar{B}{\isacharbar}{\kern0pt}{\isacharbraceright}{\kern0pt}{\isasymrbrakk}\ {\isasymLongrightarrow}\ \isaconst{idv{\isacharunderscore}{\kern0pt}D}\ \isavar{{\isasymnu}}\ {\isacharparenleft}{\kern0pt}\isaconst{idv{\isacharunderscore}{\kern0pt}kb}\ \isavar{{\isasymnu}}\ {\isacharparenleft}{\kern0pt}\isavar{K}\ {\isacharplus}{\kern0pt}\ {\isadigit{3}}\ {\isacharasterisk}{\kern0pt}\ \isavar{m}{\isacharparenright}{\kern0pt}{\isacharparenright}{\kern0pt}\ \isavar{M}\ {\isacharbraceleft}{\kern0pt}{\isacharbar}{\kern0pt}\isaconst{idv{\isacharunderscore}{\kern0pt}rN}\ {\isacharparenleft}{\kern0pt}\isaconst{idv{\isacharunderscore}{\kern0pt}allc}\ \isavar{m}\ \isavar{B}{\isacharparenright}{\kern0pt}{\isacharbar}{\kern0pt}{\isacharbraceright}{\kern0pt}}%
}%
\SNIP{SIGA-Paper-Statements:thm:idv-ax-qfR-0}{%
\isakeywordONE{thm}\isamarkupfalse%
\ idv{\isacharunderscore}{\kern0pt}ax{\isacharunderscore}{\kern0pt}qfR%
\isanewline%
}%
\SNIP{SIGA-Paper-Statements:thm:idv-ax-qfR-1}{%
\isa{{\isasymlbrakk}\isaconst{idv{\isacharunderscore}{\kern0pt}qfR}\ \isavar{B}{\isacharsemicolon}{\kern0pt}\ \isaconst{idv{\isacharunderscore}{\kern0pt}cl}\ {\isadigit{0}}\ \isavar{B}{\isacharsemicolon}{\kern0pt}\ \isaconst{idv{\isacharunderscore}{\kern0pt}true}\ \isavar{B}{\isacharsemicolon}{\kern0pt}\ \isavar{B}\ {\isacharbar}{\kern0pt}{\isasymin}{\isacharbar}{\kern0pt}\ \isavar{{\isasymTheta}}{\isasymrbrakk}\ {\isasymLongrightarrow}\ \isaconst{idv{\isacharunderscore}{\kern0pt}D}\ \isavar{{\isasymnu}}\ {\isacharparenleft}{\kern0pt}\isaconst{idv{\isacharunderscore}{\kern0pt}kb}\ \isavar{{\isasymnu}}\ {\isacharparenleft}{\kern0pt}\isaconst{idv{\isacharunderscore}{\kern0pt}len}\ \isavar{B}{\isacharparenright}{\kern0pt}{\isacharparenright}{\kern0pt}\ \isavar{m}\ \isavar{{\isasymTheta}}}%
}%
\SNIP{SIGA-Paper-Statements:thm:idv-ax-ind-0}{%
\isakeywordONE{thm}\isamarkupfalse%
\ idv{\isacharunderscore}{\kern0pt}ax{\isacharunderscore}{\kern0pt}ind%
\isanewline%
}%
\SNIP{SIGA-Paper-Statements:thm:idv-ax-ind-1}{%
\isa{\isaconst{idv{\isacharunderscore}{\kern0pt}cl}\ {\isadigit{1}}\ \isavar{F}\ {\isasymLongrightarrow}\ \isaconst{idv{\isacharunderscore}{\kern0pt}D}\ \isavar{{\isasymnu}}\ {\isacharparenleft}{\kern0pt}\isaconst{idv{\isacharunderscore}{\kern0pt}kb}\ \isavar{{\isasymnu}}\ {\isacharparenleft}{\kern0pt}\isaconst{idv{\isacharunderscore}{\kern0pt}len}\ {\isacharparenleft}{\kern0pt}\isaconst{idv{\isacharunderscore}{\kern0pt}rN}\ \isavar{F}{\isacharparenright}{\kern0pt}\ {\isacharplus}{\kern0pt}\ {\isadigit{8}}{\isacharparenright}{\kern0pt}{\isacharparenright}{\kern0pt}\ \isavar{m}\ {\isacharbraceleft}{\kern0pt}{\isacharbar}{\kern0pt}\isaconst{idv{\isacharunderscore}{\kern0pt}rN}\ {\isacharparenleft}{\kern0pt}\isaconst{idv{\isacharunderscore}{\kern0pt}ind}\ \isavar{F}{\isacharparenright}{\kern0pt}{\isacharbar}{\kern0pt}{\isacharbraceright}{\kern0pt}}%
}%
\SNIP{SIGA-Paper-Statements:thm:idv-ax-p1-0}{%
\isakeywordONE{thm}\isamarkupfalse%
\ idv{\isacharunderscore}{\kern0pt}ax{\isacharunderscore}{\kern0pt}p{\isadigit{1}}%
\isanewline%
}%
\SNIP{SIGA-Paper-Statements:thm:idv-ax-p1-1}{%
\isa{\isaconst{idv{\isacharunderscore}{\kern0pt}opwf}\ \isavar{A}\ {\isasymLongrightarrow}\ \isaconst{idv{\isacharunderscore}{\kern0pt}D}\ \isavar{{\isasymnu}}\ {\isacharparenleft}{\kern0pt}\isaconst{idv{\isacharunderscore}{\kern0pt}kb}\ \isavar{{\isasymnu}}\ {\isacharparenleft}{\kern0pt}\isaconst{idv{\isacharunderscore}{\kern0pt}len}\ {\isacharparenleft}{\kern0pt}\isaconst{idv{\isacharunderscore}{\kern0pt}rN}\ {\isacharparenleft}{\kern0pt}\isaconst{idv{\isacharunderscore}{\kern0pt}Ay}\ \isavar{A}{\isacharparenright}{\kern0pt}{\isacharparenright}{\kern0pt}\ {\isacharplus}{\kern0pt}\ {\isadigit{1}}{\isadigit{0}}{\isacharparenright}{\kern0pt}{\isacharparenright}{\kern0pt}\ \isavar{m}\ {\isacharbraceleft}{\kern0pt}{\isacharbar}{\kern0pt}\isaconst{idv{\isacharunderscore}{\kern0pt}rN}\ {\isacharparenleft}{\kern0pt}\isaconst{idv{\isacharunderscore}{\kern0pt}P{\isadigit{1}}}\ \isavar{A}{\isacharparenright}{\kern0pt}{\isacharbar}{\kern0pt}{\isacharbraceright}{\kern0pt}}%
}%
\SNIP{SIGA-Paper-Statements:thm:idv-ax-p2-0}{%
\isakeywordONE{thm}\isamarkupfalse%
\ idv{\isacharunderscore}{\kern0pt}ax{\isacharunderscore}{\kern0pt}p{\isadigit{2}}%
\isanewline%
}%
\SNIP{SIGA-Paper-Statements:thm:idv-ax-p2-1}{%
\isa{{\isasymlbrakk}\isaconst{idv{\isacharunderscore}{\kern0pt}opwf}\ \isavar{A}{\isacharsemicolon}{\kern0pt}\ \isavar{u}\ {\isacharless}{\kern0pt}\ \isavar{{\isasymnu}}{\isacharsemicolon}{\kern0pt}\ \isaconst{idv{\isacharunderscore}{\kern0pt}cl}\ {\isadigit{1}}\ \isavar{F}{\isasymrbrakk}\ {\isasymLongrightarrow}\ \isaconst{idv{\isacharunderscore}{\kern0pt}D}\ \isavar{{\isasymnu}}\ {\isacharparenleft}{\kern0pt}\isaconst{idv{\isacharunderscore}{\kern0pt}kb}\ \isavar{{\isasymnu}}\ {\isacharparenleft}{\kern0pt}\isaconst{idv{\isacharunderscore}{\kern0pt}len}\ {\isacharparenleft}{\kern0pt}\isaconst{idv{\isacharunderscore}{\kern0pt}rN}\ \isavar{F}{\isacharparenright}{\kern0pt}\ {\isacharplus}{\kern0pt}\ {\isadigit{8}}{\isacharparenright}{\kern0pt}{\isacharparenright}{\kern0pt}\ {\isadigit{1}}\ {\isacharbraceleft}{\kern0pt}{\isacharbar}{\kern0pt}\isaconst{idv{\isacharunderscore}{\kern0pt}rN}\ {\isacharparenleft}{\kern0pt}\isaconst{idv{\isacharunderscore}{\kern0pt}P{\isadigit{2}}}\ \isavar{A}\ \isavar{u}\ \isavar{F}{\isacharparenright}{\kern0pt}{\isacharbar}{\kern0pt}{\isacharbraceright}{\kern0pt}}%
}%
\SNIP{SIGA-Paper-Statements:thm:idv-pl-inst-0}{%
\isakeywordONE{thm}\isamarkupfalse%
\ idv{\isacharunderscore}{\kern0pt}pl{\isacharunderscore}{\kern0pt}inst%
\isanewline%
}%
\SNIP{SIGA-Paper-Statements:thm:idv-pl-inst-1}{%
\isa{\isaconst{idv{\isacharunderscore}{\kern0pt}D}\ \isavar{{\isasymnu}}\ {\isacharparenleft}{\kern0pt}\isaconst{idv{\isacharunderscore}{\kern0pt}kb}\ \isavar{{\isasymnu}}\ {\isadigit{6}}{\isacharparenright}{\kern0pt}\ \isavar{m}\ {\isacharbraceleft}{\kern0pt}{\isacharbar}{\kern0pt}\isaconst{VAnd}\ {\isacharparenleft}{\kern0pt}\isaconst{VOr}\ {\isacharparenleft}{\kern0pt}\isaconst{VNPl}\ \isavar{A}\ {\isacharparenleft}{\kern0pt}\isaconst{id{\isadigit{1}}{\isacharunderscore}{\kern0pt}num}\ \isavar{a}{\isacharparenright}{\kern0pt}\ {\isacharparenleft}{\kern0pt}\isaconst{id{\isadigit{1}}{\isacharunderscore}{\kern0pt}num}\ \isavar{b}{\isacharparenright}{\kern0pt}\ {\isacharparenleft}{\kern0pt}\isaconst{id{\isadigit{1}}{\isacharunderscore}{\kern0pt}num}\ \isavar{c}{\isacharparenright}{\kern0pt}{\isacharparenright}{\kern0pt}\ {\isacharparenleft}{\kern0pt}\isaconst{VAnd}\ {\isacharparenleft}{\kern0pt}\isaconst{VR}\ \isaconst{idv{\isacharunderscore}{\kern0pt}Lt}\ {\isacharbrackleft}{\kern0pt}\isaconst{id{\isadigit{1}}{\isacharunderscore}{\kern0pt}num}\ \isavar{b}{\isacharcomma}{\kern0pt}\ \isaconst{id{\isadigit{1}}{\isacharunderscore}{\kern0pt}num}\ \isavar{a}{\isacharbrackright}{\kern0pt}{\isacharparenright}{\kern0pt}\ {\isacharparenleft}{\kern0pt}\isaconst{VPA}\ \isavar{A}\ {\isacharparenleft}{\kern0pt}\isaconst{id{\isadigit{1}}{\isacharunderscore}{\kern0pt}num}\ \isavar{b}{\isacharparenright}{\kern0pt}\ {\isacharparenleft}{\kern0pt}\isaconst{id{\isadigit{1}}{\isacharunderscore}{\kern0pt}num}\ \isavar{c}{\isacharparenright}{\kern0pt}{\isacharparenright}{\kern0pt}{\isacharparenright}{\kern0pt}{\isacharparenright}{\kern0pt}\ {\isacharparenleft}{\kern0pt}\isaconst{VOr}\ {\isacharparenleft}{\kern0pt}\isaconst{VNR}\ \isaconst{idv{\isacharunderscore}{\kern0pt}Lt}\ {\isacharbrackleft}{\kern0pt}\isaconst{id{\isadigit{1}}{\isacharunderscore}{\kern0pt}num}\ \isavar{b}{\isacharcomma}{\kern0pt}\ \isaconst{id{\isadigit{1}}{\isacharunderscore}{\kern0pt}num}\ \isavar{a}{\isacharbrackright}{\kern0pt}{\isacharparenright}{\kern0pt}\ {\isacharparenleft}{\kern0pt}\isaconst{VOr}\ {\isacharparenleft}{\kern0pt}\isaconst{VNPA}\ \isavar{A}\ {\isacharparenleft}{\kern0pt}\isaconst{id{\isadigit{1}}{\isacharunderscore}{\kern0pt}num}\ \isavar{b}{\isacharparenright}{\kern0pt}\ {\isacharparenleft}{\kern0pt}\isaconst{id{\isadigit{1}}{\isacharunderscore}{\kern0pt}num}\ \isavar{c}{\isacharparenright}{\kern0pt}{\isacharparenright}{\kern0pt}\ {\isacharparenleft}{\kern0pt}\isaconst{VPl}\ \isavar{A}\ {\isacharparenleft}{\kern0pt}\isaconst{id{\isadigit{1}}{\isacharunderscore}{\kern0pt}num}\ \isavar{a}{\isacharparenright}{\kern0pt}\ {\isacharparenleft}{\kern0pt}\isaconst{id{\isadigit{1}}{\isacharunderscore}{\kern0pt}num}\ \isavar{b}{\isacharparenright}{\kern0pt}\ {\isacharparenleft}{\kern0pt}\isaconst{id{\isadigit{1}}{\isacharunderscore}{\kern0pt}num}\ \isavar{c}{\isacharparenright}{\kern0pt}{\isacharparenright}{\kern0pt}{\isacharparenright}{\kern0pt}{\isacharparenright}{\kern0pt}{\isacharbar}{\kern0pt}{\isacharbraceright}{\kern0pt}}%
}%
\SNIP{SIGA-Paper-Statements:thm:idv-eq-kb-0}{%
\isakeywordONE{thm}\isamarkupfalse%
\ idv{\isacharunderscore}{\kern0pt}eq{\isacharunderscore}{\kern0pt}kb%
\isanewline%
}%
\SNIP{SIGA-Paper-Statements:thm:idv-eq-kb-1}{%
\isa{{\isasymlbrakk}\isaconst{VOr}\ {\isacharparenleft}{\kern0pt}\isaconst{VNR}\ \isaconst{idv{\isacharunderscore}{\kern0pt}Eq}\ {\isacharbrackleft}{\kern0pt}\isaconst{id{\isadigit{1}}{\isacharunderscore}{\kern0pt}num}\ \isavar{a}{\isacharcomma}{\kern0pt}\ \isaconst{id{\isadigit{1}}{\isacharunderscore}{\kern0pt}num}\ \isavar{b}{\isacharbrackright}{\kern0pt}{\isacharparenright}{\kern0pt}\ {\isacharparenleft}{\kern0pt}\isaconst{VOr}\ {\isacharparenleft}{\kern0pt}\isaconst{idv{\isacharunderscore}{\kern0pt}neg}\ \isavar{X}{\isacharparenright}{\kern0pt}\ \isavar{Y}{\isacharparenright}{\kern0pt}\ {\isacharbar}{\kern0pt}{\isasymin}{\isacharbar}{\kern0pt}\ \isavar{{\isasymTheta}}{\isacharsemicolon}{\kern0pt}\ \isavar{a}\ {\isacharequal}{\kern0pt}\ \isavar{b}\ {\isasymLongrightarrow}\ \isavar{Y}\ {\isacharequal}{\kern0pt}\ \isavar{X}{\isacharsemicolon}{\kern0pt}\ \isaconst{idv{\isacharunderscore}{\kern0pt}cl}\ {\isadigit{0}}\ \isavar{X}{\isacharsemicolon}{\kern0pt}\ \isaconst{idv{\isacharunderscore}{\kern0pt}len}\ \isavar{X}\ {\isasymle}\ {\isadigit{2}}{\isasymrbrakk}\ {\isasymLongrightarrow}\ \isaconst{idv{\isacharunderscore}{\kern0pt}D}\ \isavar{{\isasymnu}}\ {\isacharparenleft}{\kern0pt}\isaconst{idv{\isacharunderscore}{\kern0pt}kb}\ \isavar{{\isasymnu}}\ {\isadigit{6}}{\isacharparenright}{\kern0pt}\ \isavar{m}\ \isavar{{\isasymTheta}}}%
}%
\SNIP{SIGA-Paper-Statements:thm:idv-l414-0}{%
\isakeywordONE{thm}\isamarkupfalse%
\ idv{\isacharunderscore}{\kern0pt}l{\isadigit{4}}{\isadigit{1}}{\isadigit{4}}%
\isanewline%
}%
\SNIP{SIGA-Paper-Statements:thm:idv-l414-1}{%
\isa{\isaconst{idv{\isacharunderscore}{\kern0pt}prv}\ \isavar{v}\ \isavar{A}\ {\isasymLongrightarrow}\ {\isasymexists}\isabound{k}{\isachardot}{\kern0pt}\ \isaconst{idv{\isacharunderscore}{\kern0pt}D}\ \isavar{v}\ {\isacharparenleft}{\kern0pt}\isaconst{idv{\isacharunderscore}{\kern0pt}kb}\ \isavar{v}\ \isabound{k}{\isacharparenright}{\kern0pt}\ \isabound{k}\ {\isacharbraceleft}{\kern0pt}{\isacharbar}{\kern0pt}\isaconst{idv{\isacharunderscore}{\kern0pt}rN}\ \isavar{A}{\isacharbar}{\kern0pt}{\isacharbraceright}{\kern0pt}}%
}%
\SNIP{SIGA-Paper-Statements:thm:idv-l414-1-0}{%
\isakeywordONE{thm}\isamarkupfalse%
\ idv{\isacharunderscore}{\kern0pt}l{\isadigit{4}}{\isadigit{1}}{\isadigit{4}}{\isacharunderscore}{\kern0pt}{\isadigit{1}}%
\isanewline%
}%
\SNIP{SIGA-Paper-Statements:thm:idv-l414-1-1}{%
\isa{\isaconst{idv{\isacharunderscore}{\kern0pt}prv}\ \isavar{v}\ \isavar{A}\ {\isasymLongrightarrow}\ {\isasymexists}\isabound{j}{\isachardot}{\kern0pt}\ \isabound{j}\ {\isasymnoteq}\ {\isadigit{0}}\ {\isasymand}\ \isaconst{idv{\isacharunderscore}{\kern0pt}D}\ \isavar{v}\ {\isacharparenleft}{\kern0pt}\isaconst{b{\isadigit{8}}{\isadigit{7}}c{\isacharunderscore}{\kern0pt}D}\ \isavar{v}\ \isabound{j}\ \isaconst{OZ}{\isacharparenright}{\kern0pt}\ {\isadigit{1}}\ {\isacharbraceleft}{\kern0pt}{\isacharbar}{\kern0pt}\isaconst{idv{\isacharunderscore}{\kern0pt}rN}\ \isavar{A}{\isacharbar}{\kern0pt}{\isacharbraceright}{\kern0pt}}%
}%
\SNIP{SIGA-Paper-Statements:thm:idv-cuts-0}{%
\isakeywordONE{thm}\isamarkupfalse%
\ idv{\isacharunderscore}{\kern0pt}cuts%
\isanewline%
}%
\SNIP{SIGA-Paper-Statements:thm:idv-cuts-1}{%
\isa{{\isasymlbrakk}{\isasymforall}\isabound{B}{\isasymin}\isaconst{set}\ \isavar{As}{\isachardot}{\kern0pt}\ \isaconst{idv{\isacharunderscore}{\kern0pt}ax}\ \isavar{v}\ \isabound{B}{\isacharsemicolon}{\kern0pt}\ \isaconst{idv{\isacharunderscore}{\kern0pt}D}\ \isavar{v}\ {\isacharparenleft}{\kern0pt}\isaconst{idv{\isacharunderscore}{\kern0pt}kb}\ \isavar{v}\ \isavar{k}{\isacharparenright}{\kern0pt}\ \isavar{M}\ {\isacharparenleft}{\kern0pt}\isavar{{\isasymDelta}}\ {\isacharbar}{\kern0pt}{\isasymunion}{\isacharbar}{\kern0pt}\ \isaconst{fset{\isacharunderscore}{\kern0pt}of{\isacharunderscore}{\kern0pt}list}\ {\isacharparenleft}{\kern0pt}\isaconst{map}\ {\isacharparenleft}{\kern0pt}{\isasymlambda}\isabound{B}{\isachardot}{\kern0pt}\ \isaconst{idv{\isacharunderscore}{\kern0pt}neg}\ {\isacharparenleft}{\kern0pt}\isaconst{idv{\isacharunderscore}{\kern0pt}rN}\ \isabound{B}{\isacharparenright}{\kern0pt}{\isacharparenright}{\kern0pt}\ \isavar{As}{\isacharparenright}{\kern0pt}{\isacharparenright}{\kern0pt}{\isasymrbrakk}\ {\isasymLongrightarrow}\ {\isasymexists}\isabound{k{\isacharprime}{\kern0pt}}\ \isabound{M{\isacharprime}{\kern0pt}}{\isachardot}{\kern0pt}\ \isaconst{idv{\isacharunderscore}{\kern0pt}D}\ \isavar{v}\ {\isacharparenleft}{\kern0pt}\isaconst{idv{\isacharunderscore}{\kern0pt}kb}\ \isavar{v}\ \isabound{k{\isacharprime}{\kern0pt}}{\isacharparenright}{\kern0pt}\ \isabound{M{\isacharprime}{\kern0pt}}\ \isavar{{\isasymDelta}}}%
}%
\SNIP{SIGA-Paper-Statements:thm:idv-ax-pair-Q-0}{%
\isakeywordONE{thm}\isamarkupfalse%
\ idv{\isacharunderscore}{\kern0pt}ax{\isacharunderscore}{\kern0pt}pair{\isacharunderscore}{\kern0pt}Q%
\isanewline%
}%
\SNIP{SIGA-Paper-Statements:thm:idv-ax-pair-Q-1}{%
\isa{\isaconst{idv{\isacharunderscore}{\kern0pt}ax}\ \isavar{v}\ {\isacharparenleft}{\kern0pt}\isaconst{idv{\isacharunderscore}{\kern0pt}pair{\isacharunderscore}{\kern0pt}Q}\ \isavar{w}\ \isavar{P}{\isacharparenright}{\kern0pt}}%
}%
\SNIP{SIGA-Paper-Statements:thm:idv-prv-Tot-wit-0}{%
\isakeywordONE{thm}\isamarkupfalse%
\ idv{\isacharunderscore}{\kern0pt}prv{\isacharunderscore}{\kern0pt}Tot{\isacharunderscore}{\kern0pt}wit%
\isanewline%
}%
\SNIP{SIGA-Paper-Statements:thm:idv-prv-Tot-wit-1}{%
\isa{{\isasymlbrakk}\isaconst{id{\isadigit{1}}{\isacharunderscore}{\kern0pt}tcl}\ {\isadigit{2}}\ \isavar{w}{\isacharsemicolon}{\kern0pt}\ {\isasymAnd}\isabound{e}{\isachardot}{\kern0pt}\ \isaconst{pr{\isadigit{2}}fi}\ \isavar{I}\ {\isacharparenleft}{\kern0pt}\isabound{e}\ {\isadigit{1}}{\isacharparenright}{\kern0pt}\ {\isacharparenleft}{\kern0pt}\isabound{e}\ {\isadigit{0}}{\isacharparenright}{\kern0pt}\ {\isacharequal}{\kern0pt}\ \isaconst{id{\isadigit{1}}{\isacharunderscore}{\kern0pt}tval}\ \isabound{e}\ \isavar{w}{\isasymrbrakk}\ {\isasymLongrightarrow}\ \isaconst{idv{\isacharunderscore}{\kern0pt}prv}\ \isavar{v}\ {\isacharparenleft}{\kern0pt}\isaconst{idv{\isacharunderscore}{\kern0pt}Tot}\ \isavar{I}{\isacharparenright}{\kern0pt}}%
}%
\SNIP{SIGA-Paper-Statements:thm:idv-prv-Tot-sub-0}{%
\isakeywordONE{thm}\isamarkupfalse%
\ idv{\isacharunderscore}{\kern0pt}prv{\isacharunderscore}{\kern0pt}Tot{\isacharunderscore}{\kern0pt}sub%
\isanewline%
}%
\SNIP{SIGA-Paper-Statements:thm:idv-prv-Tot-sub-1}{%
\isa{{\isasymlbrakk}\isaconst{idv{\isacharunderscore}{\kern0pt}prv}\ \isavar{v}\ {\isacharparenleft}{\kern0pt}\isaconst{idv{\isacharunderscore}{\kern0pt}Tot}\ \isavar{g}{\isacharparenright}{\kern0pt}{\isacharsemicolon}{\kern0pt}\ \isaconst{idv{\isacharunderscore}{\kern0pt}prv}\ \isavar{v}\ {\isacharparenleft}{\kern0pt}\isaconst{idv{\isacharunderscore}{\kern0pt}Tot}\ \isavar{h{\isadigit{1}}{\isachardot}{\kern0pt}{\isadigit{0}}}{\isacharparenright}{\kern0pt}{\isacharsemicolon}{\kern0pt}\ \isaconst{idv{\isacharunderscore}{\kern0pt}prv}\ \isavar{v}\ {\isacharparenleft}{\kern0pt}\isaconst{idv{\isacharunderscore}{\kern0pt}Tot}\ \isavar{h{\isadigit{2}}{\isachardot}{\kern0pt}{\isadigit{0}}}{\isacharparenright}{\kern0pt}{\isasymrbrakk}\ {\isasymLongrightarrow}\ \isaconst{idv{\isacharunderscore}{\kern0pt}prv}\ \isavar{v}\ {\isacharparenleft}{\kern0pt}\isaconst{idv{\isacharunderscore}{\kern0pt}Tot}\ {\isacharparenleft}{\kern0pt}\isaconst{prSub}\ \isavar{g}\ \isavar{h{\isadigit{1}}{\isachardot}{\kern0pt}{\isadigit{0}}}\ \isavar{h{\isadigit{2}}{\isachardot}{\kern0pt}{\isadigit{0}}}{\isacharparenright}{\kern0pt}{\isacharparenright}{\kern0pt}}%
}%
\SNIP{SIGA-Paper-Statements:thm:idv-prv-Tot-rec-0}{%
\isakeywordONE{thm}\isamarkupfalse%
\ idv{\isacharunderscore}{\kern0pt}prv{\isacharunderscore}{\kern0pt}Tot{\isacharunderscore}{\kern0pt}rec%
\isanewline%
}%
\SNIP{SIGA-Paper-Statements:thm:idv-prv-Tot-rec-1}{%
\isa{{\isasymlbrakk}\isaconst{idv{\isacharunderscore}{\kern0pt}prv}\ \isavar{v}\ {\isacharparenleft}{\kern0pt}\isaconst{idv{\isacharunderscore}{\kern0pt}Tot}\ \isavar{g}{\isacharparenright}{\kern0pt}{\isacharsemicolon}{\kern0pt}\ \isaconst{idv{\isacharunderscore}{\kern0pt}prv}\ \isavar{v}\ {\isacharparenleft}{\kern0pt}\isaconst{idv{\isacharunderscore}{\kern0pt}Tot}\ \isavar{h}{\isacharparenright}{\kern0pt}{\isacharsemicolon}{\kern0pt}\ \isaconst{idv{\isacharunderscore}{\kern0pt}prv}\ \isavar{v}\ {\isacharparenleft}{\kern0pt}\isaconst{idv{\isacharunderscore}{\kern0pt}Tot}\ \isavar{h{\isacharprime}{\kern0pt}}{\isacharparenright}{\kern0pt}{\isasymrbrakk}\ {\isasymLongrightarrow}\ \isaconst{idv{\isacharunderscore}{\kern0pt}prv}\ \isavar{v}\ {\isacharparenleft}{\kern0pt}\isaconst{idv{\isacharunderscore}{\kern0pt}Tot}\ {\isacharparenleft}{\kern0pt}\isaconst{prRec}\ \isavar{g}\ \isavar{h}\ \isavar{h{\isacharprime}{\kern0pt}}{\isacharparenright}{\kern0pt}{\isacharparenright}{\kern0pt}}%
}%
\SNIP{SIGA-Paper-Statements:thm:idv-W-pl1-0}{%
\isakeywordONE{thm}\isamarkupfalse%
\ idv{\isacharunderscore}{\kern0pt}W{\isacharunderscore}{\kern0pt}pl{\isadigit{1}}%
\isanewline%
}%
\SNIP{SIGA-Paper-Statements:thm:idv-W-pl1-1}{%
\isa{\isaconst{idv{\isacharunderscore}{\kern0pt}pl{\isadigit{1}}}\ {\isacharparenleft}{\kern0pt}\isaconst{idv{\isacharunderscore}{\kern0pt}NDS}\ \isavar{R}\ \isavar{S}\ {\isasymtriangleright}\ \isaconst{idv{\isacharunderscore}{\kern0pt}neg}\ {\isacharparenleft}{\kern0pt}\isaconst{idv{\isacharunderscore}{\kern0pt}TI}\ \isavar{R}\ {\isacharparenleft}{\kern0pt}\isaconst{idv{\isacharunderscore}{\kern0pt}F{\isadigit{0}}}\ \isavar{R}\ \isavar{S}{\isacharparenright}{\kern0pt}{\isacharparenright}{\kern0pt}\ {\isasymtriangleright}\ \isaconst{fset{\isacharunderscore}{\kern0pt}of{\isacharunderscore}{\kern0pt}list}\ {\isacharparenleft}{\kern0pt}\isaconst{map}\ \isaconst{idv{\isacharunderscore}{\kern0pt}neg}\ {\isacharbrackleft}{\kern0pt}\isaconst{idv{\isacharunderscore}{\kern0pt}Tot}\ \isavar{S}{\isacharcomma}{\kern0pt}\ \isaconst{idv{\isacharunderscore}{\kern0pt}Q}\ \isavar{R}\ \isavar{S}{\isacharbrackright}{\kern0pt}{\isacharparenright}{\kern0pt}{\isacharparenright}{\kern0pt}}%
}%
\SNIP{SIGA-Paper-Statements:thm:idv-AE-mono-0}{%
\isakeywordONE{thm}\isamarkupfalse%
\ idv{\isacharunderscore}{\kern0pt}AE{\isacharunderscore}{\kern0pt}mono%
\isanewline%
}%
\SNIP{SIGA-Paper-Statements:thm:idv-AE-mono-1}{%
\isa{{\isasymlbrakk}{\isasymAnd}\isabound{n}\ \isabound{j}{\isachardot}{\kern0pt}\ \isavar{P}\ {\isacharbrackleft}{\kern0pt}\isabound{n}{\isacharcomma}{\kern0pt}\ \isabound{j}{\isacharbrackright}{\kern0pt}\ {\isasymLongrightarrow}\ \isavar{P{\isacharprime}{\kern0pt}}\ {\isacharbrackleft}{\kern0pt}\isabound{n}{\isacharcomma}{\kern0pt}\ \isabound{j}{\isacharbrackright}{\kern0pt}{\isacharsemicolon}{\kern0pt}\ \isaconst{idv{\isacharunderscore}{\kern0pt}prv}\ \isavar{v}\ {\isacharparenleft}{\kern0pt}\isaconst{VAll}\ {\isacharparenleft}{\kern0pt}\isaconst{VEx}\ {\isacharparenleft}{\kern0pt}\isaconst{VR}\ \isavar{P}\ {\isacharbrackleft}{\kern0pt}\isaconst{TV}\ {\isadigit{1}}{\isacharcomma}{\kern0pt}\ \isaconst{TV}\ {\isadigit{0}}{\isacharbrackright}{\kern0pt}{\isacharparenright}{\kern0pt}{\isacharparenright}{\kern0pt}{\isacharparenright}{\kern0pt}{\isasymrbrakk}\ {\isasymLongrightarrow}\ \isaconst{idv{\isacharunderscore}{\kern0pt}prv}\ \isavar{v}\ {\isacharparenleft}{\kern0pt}\isaconst{VAll}\ {\isacharparenleft}{\kern0pt}\isaconst{VEx}\ {\isacharparenleft}{\kern0pt}\isaconst{VR}\ \isavar{P{\isacharprime}{\kern0pt}}\ {\isacharbrackleft}{\kern0pt}\isaconst{TV}\ {\isadigit{1}}{\isacharcomma}{\kern0pt}\ \isaconst{TV}\ {\isadigit{0}}{\isacharbrackright}{\kern0pt}{\isacharparenright}{\kern0pt}{\isacharparenright}{\kern0pt}{\isacharparenright}{\kern0pt}}%
}%
\SNIP{SIGA-Paper-Statements:thm:idu-TI-B87-0}{%
\isakeywordONE{thm}\isamarkupfalse%
\ idu{\isacharunderscore}{\kern0pt}TI{\isacharunderscore}{\kern0pt}B{\isadigit{8}}{\isadigit{7}}%
\isanewline%
}%
\SNIP{SIGA-Paper-Statements:thm:idu-TI-B87-1}{%
\isa{\isaconst{idv{\isacharunderscore}{\kern0pt}prv}\ \isavar{v}\ {\isacharparenleft}{\kern0pt}\isaconst{idv{\isacharunderscore}{\kern0pt}TI}\ \isaconst{idu{\isacharunderscore}{\kern0pt}RU}\ {\isacharparenleft}{\kern0pt}\isaconst{idv{\isacharunderscore}{\kern0pt}F{\isadigit{0}}}\ \isaconst{idu{\isacharunderscore}{\kern0pt}RU}\ \isaconst{rga{\isachardot}{\kern0pt}oSeqU}{\isacharparenright}{\kern0pt}{\isacharparenright}{\kern0pt}\ {\isasymLongrightarrow}\ \isaconst{idv{\isacharunderscore}{\kern0pt}prv}\ \isavar{v}\ \isaconst{idu{\isacharunderscore}{\kern0pt}B{\isadigit{8}}{\isadigit{7}}SU}}%
}%
\SNIP{SIGA-Paper-Statements:thm:idv-thm40-ctrl-0}{%
\isakeywordONE{thm}\isamarkupfalse%
\ idv{\isacharunderscore}{\kern0pt}thm{\isadigit{4}}{\isadigit{0}}{\isacharunderscore}{\kern0pt}ctrl%
\isanewline%
}%
\SNIP{SIGA-Paper-Statements:thm:idv-thm40-ctrl-1}{%
\isa{{\isasymexists}\isabound{p}{\isachardot}{\kern0pt}\ {\isasymforall}\isabound{n}{\isasymge}\isabound{p}{\isachardot}{\kern0pt}\ {\isasymexists}\isabound{k}{\isacharless}{\kern0pt}\isaconst{b{\isadigit{8}}{\isadigit{7}}c{\isacharunderscore}{\kern0pt}H}\ {\isacharparenleft}{\kern0pt}\isaconst{b{\isadigit{8}}{\isadigit{7}}c{\isacharunderscore}{\kern0pt}c}\ \isavar{v}\ \isabound{n}{\isacharparenright}{\kern0pt}\ {\isadigit{1}}{\isachardot}{\kern0pt}\ \isaconst{idv{\isacharunderscore}{\kern0pt}true}\ {\isacharparenleft}{\kern0pt}\isaconst{idv{\isacharunderscore}{\kern0pt}inst}\ {\isacharparenleft}{\kern0pt}\isaconst{id{\isadigit{1}}{\isacharunderscore}{\kern0pt}num}\ \isabound{n}{\isacharparenright}{\kern0pt}\ {\isacharparenleft}{\kern0pt}\isaconst{idv{\isacharunderscore}{\kern0pt}inst}\ {\isacharparenleft}{\kern0pt}\isaconst{id{\isadigit{1}}{\isacharunderscore}{\kern0pt}num}\ \isabound{k}{\isacharparenright}{\kern0pt}\ {\isacharparenleft}{\kern0pt}\isaconst{VR}\ \isaconst{idv{\isacharunderscore}{\kern0pt}Eq}\ {\isacharbrackleft}{\kern0pt}\isaconst{TV}\ {\isadigit{1}}{\isacharcomma}{\kern0pt}\ \isaconst{TV}\ {\isadigit{0}}{\isacharbrackright}{\kern0pt}{\isacharparenright}{\kern0pt}{\isacharparenright}{\kern0pt}{\isacharparenright}{\kern0pt}}%
}%
\SNIP{SIGA-Paper-Statements:thm:idv-pos-star-ctrl-0}{%
\isakeywordONE{thm}\isamarkupfalse%
\ idv{\isacharunderscore}{\kern0pt}pos{\isacharunderscore}{\kern0pt}star{\isacharunderscore}{\kern0pt}ctrl%
\isanewline%
}%
\SNIP{SIGA-Paper-Statements:thm:idv-pos-star-ctrl-1}{%
\isa{\isaconst{idv{\isacharunderscore}{\kern0pt}pos}\ {\isadigit{2}}\ \isavar{C}\ {\isasymLongrightarrow}\ \isaconst{idv{\isacharunderscore}{\kern0pt}pos}\ {\isadigit{2}}\ {\isacharparenleft}{\kern0pt}\isaconst{idv{\isacharunderscore}{\kern0pt}star}\ {\isacharparenleft}{\kern0pt}\isaconst{QX}\ {\isacharparenleft}{\kern0pt}\isaconst{TV}\ {\isadigit{0}}{\isacharparenright}{\kern0pt}{\isacharparenright}{\kern0pt}\ {\isadigit{1}}\ {\isacharparenleft}{\kern0pt}\isaconst{VNat}\ {\isacharparenleft}{\kern0pt}\isaconst{TV}\ {\isadigit{0}}{\isacharparenright}{\kern0pt}{\isacharparenright}{\kern0pt}\ \isavar{C}{\isacharparenright}{\kern0pt}}%
}%
\SNIP{SIGA-Paper-Statements:thm:idv-l46-ctrl-om-0}{%
\isakeywordONE{thm}\isamarkupfalse%
\ idv{\isacharunderscore}{\kern0pt}l{\isadigit{4}}{\isadigit{6}}{\isacharunderscore}{\kern0pt}ctrl{\isacharunderscore}{\kern0pt}om%
\isanewline%
}%
\SNIP{SIGA-Paper-Statements:thm:idv-l46-ctrl-om-1}{%
\isa{\isaconst{idv{\isacharunderscore}{\kern0pt}D}\ {\isadigit{2}}\ {\isacharparenleft}{\kern0pt}\isaconst{OP}\ {\isadigit{2}}\ {\isacharparenleft}{\kern0pt}\isaconst{id{\isadigit{1}}g{\isacharunderscore}{\kern0pt}add}\ {\isacharparenleft}{\kern0pt}\isaconst{idv{\isacharunderscore}{\kern0pt}kb}\ {\isadigit{2}}\ {\isadigit{0}}{\isacharparenright}{\kern0pt}\ {\isacharparenleft}{\kern0pt}\isaconst{OP}\ {\isadigit{2}}\ \isaconst{OZ}\ \isaconst{OZ}{\isacharparenright}{\kern0pt}{\isacharparenright}{\kern0pt}\ \isaconst{OZ}{\isacharparenright}{\kern0pt}\ {\isadigit{1}}\ {\isacharbraceleft}{\kern0pt}{\isacharbar}{\kern0pt}\isaconst{idv{\isacharunderscore}{\kern0pt}neg}\ {\isacharparenleft}{\kern0pt}\isaconst{idv{\isacharunderscore}{\kern0pt}G}\ {\isacharparenleft}{\kern0pt}\isaconst{QX}\ {\isacharparenleft}{\kern0pt}\isaconst{TV}\ {\isadigit{0}}{\isacharparenright}{\kern0pt}{\isacharparenright}{\kern0pt}\ {\isadigit{1}}\ {\isacharparenleft}{\kern0pt}\isaconst{VNat}\ {\isacharparenleft}{\kern0pt}\isaconst{TV}\ {\isadigit{0}}{\isacharparenright}{\kern0pt}{\isacharparenright}{\kern0pt}{\isacharparenright}{\kern0pt}{\isacharcomma}{\kern0pt}\ \isaconst{VNPA}\ {\isacharparenleft}{\kern0pt}\isaconst{QX}\ {\isacharparenleft}{\kern0pt}\isaconst{TV}\ {\isadigit{0}}{\isacharparenright}{\kern0pt}{\isacharparenright}{\kern0pt}\ {\isacharparenleft}{\kern0pt}\isaconst{id{\isadigit{1}}{\isacharunderscore}{\kern0pt}num}\ {\isadigit{1}}{\isacharparenright}{\kern0pt}\ {\isacharparenleft}{\kern0pt}\isaconst{id{\isadigit{1}}{\isacharunderscore}{\kern0pt}num}\ {\isadigit{5}}{\isacharparenright}{\kern0pt}{\isacharcomma}{\kern0pt}\ \isaconst{VNat}\ {\isacharparenleft}{\kern0pt}\isaconst{id{\isadigit{1}}{\isacharunderscore}{\kern0pt}num}\ {\isadigit{5}}{\isacharparenright}{\kern0pt}{\isacharbar}{\kern0pt}{\isacharbraceright}{\kern0pt}}%
}%
\SNIP{SIGA-Paper-Statements:thm:idv-Tsh-ctrl-0}{%
\isakeywordONE{thm}\isamarkupfalse%
\ idv{\isacharunderscore}{\kern0pt}Tsh{\isacharunderscore}{\kern0pt}ctrl%
\isanewline%
}%
\SNIP{SIGA-Paper-Statements:thm:idv-Tsh-ctrl-1}{%
\isa{\isaconst{idv{\isacharunderscore}{\kern0pt}prv}\ \isavar{v}\ {\isacharparenleft}{\kern0pt}\isaconst{idv{\isacharunderscore}{\kern0pt}Tsh}\ \isaconst{idv{\isacharunderscore}{\kern0pt}Eq}{\isacharparenright}{\kern0pt}}%
}%
\SNIP{SIGA-Paper-Statements:thm:idv-ctlU-prv-0}{%
\isakeywordONE{thm}\isamarkupfalse%
\ idv{\isacharunderscore}{\kern0pt}ctlU{\isacharunderscore}{\kern0pt}prv%
\isanewline%
}%
\SNIP{SIGA-Paper-Statements:thm:idv-ctlU-prv-1}{%
\isa{\isaconst{idv{\isacharunderscore}{\kern0pt}prv}\ \isavar{v}\ {\isacharparenleft}{\kern0pt}\isaconst{VAll}\ {\isacharparenleft}{\kern0pt}\isaconst{VAll}\ {\isacharparenleft}{\kern0pt}\isaconst{VEx}\ {\isacharparenleft}{\kern0pt}\isaconst{VEx}\ {\isacharparenleft}{\kern0pt}\isaconst{VAnd}\ {\isacharparenleft}{\kern0pt}\isaconst{VR}\ \isaconst{idv{\isacharunderscore}{\kern0pt}Eq}\ {\isacharbrackleft}{\kern0pt}\isaconst{TS}\ {\isacharparenleft}{\kern0pt}\isaconst{TV}\ {\isadigit{0}}{\isacharparenright}{\kern0pt}{\isacharcomma}{\kern0pt}\ \isaconst{TV}\ {\isadigit{1}}{\isacharbrackright}{\kern0pt}{\isacharparenright}{\kern0pt}\ {\isacharparenleft}{\kern0pt}\isaconst{VR}\ \isaconst{idv{\isacharunderscore}{\kern0pt}ctlR}\ {\isacharbrackleft}{\kern0pt}\isaconst{TV}\ {\isadigit{3}}{\isacharcomma}{\kern0pt}\ \isaconst{TS}\ {\isacharparenleft}{\kern0pt}\isaconst{TV}\ {\isadigit{2}}{\isacharparenright}{\kern0pt}{\isacharcomma}{\kern0pt}\ \isaconst{TV}\ {\isadigit{0}}{\isacharbrackright}{\kern0pt}{\isacharparenright}{\kern0pt}{\isacharparenright}{\kern0pt}{\isacharparenright}{\kern0pt}{\isacharparenright}{\kern0pt}{\isacharparenright}{\kern0pt}{\isacharparenright}{\kern0pt}}%
}%
\SNIP{SIGA-Paper-Statements:thm:idv-Tk-ctrl-0}{%
\isakeywordONE{thm}\isamarkupfalse%
\ idv{\isacharunderscore}{\kern0pt}Tk{\isacharunderscore}{\kern0pt}ctrl%
\isanewline%
}%
\SNIP{SIGA-Paper-Statements:thm:idv-Tk-ctrl-1}{%
\isa{\isaconst{idv{\isacharunderscore}{\kern0pt}prv}\ \isavar{v}\ {\isacharparenleft}{\kern0pt}\isaconst{idv{\isacharunderscore}{\kern0pt}Tk}\ \isaconst{idv{\isacharunderscore}{\kern0pt}ctlR}\ \isavar{w}{\isacharparenright}{\kern0pt}}%
}%
\SNIP{SIGA-Paper-Statements:thm:idw-kb-def-0}{%
\isakeywordONE{thm}\isamarkupfalse%
\ idw{\isacharunderscore}{\kern0pt}kb{\isacharunderscore}{\kern0pt}def%
\isanewline%
}%
\SNIP{SIGA-Paper-Statements:thm:idw-kb-def-1}{%
\isa{\isaconst{idw{\isacharunderscore}{\kern0pt}kb}\ \isavar{k}\ {\isacharequal}{\kern0pt}\ \isaconst{b{\isadigit{8}}{\isadigit{7}}cw{\isacharunderscore}{\kern0pt}D}\ {\isacharparenleft}{\kern0pt}\isaconst{Suc}\ {\isacharparenleft}{\kern0pt}\isaconst{Suc}\ \isavar{k}{\isacharparenright}{\kern0pt}{\isacharparenright}{\kern0pt}\ \isaconst{WZ}}%
}%
\SNIP{SIGA-Paper-Statements:thm:idw-c-def-0}{%
\isakeywordONE{thm}\isamarkupfalse%
\ idw{\isacharunderscore}{\kern0pt}c{\isacharunderscore}{\kern0pt}def%
\isanewline%
}%
\SNIP{SIGA-Paper-Statements:thm:idw-c-def-1}{%
\isa{\isaconst{idw{\isacharunderscore}{\kern0pt}c}\ \isavar{v}\ \isavar{m}\ {\isacharequal}{\kern0pt}\ \isaconst{WP}\ {\isacharparenleft}{\kern0pt}\isaconst{Some}\ {\isadigit{0}}{\isacharparenright}{\kern0pt}\ {\isacharparenleft}{\kern0pt}\isaconst{idw{\isacharunderscore}{\kern0pt}Dv}\ \isavar{v}\ \isavar{m}\ \isaconst{WZ}{\isacharparenright}{\kern0pt}\ \isaconst{WZ}}%
}%
\SNIP{SIGA-Paper-Statements:thm:idw-l24a-0}{%
\isakeywordONE{thm}\isamarkupfalse%
\ idw{\isacharunderscore}{\kern0pt}l{\isadigit{2}}{\isadigit{4}}a%
\isanewline%
}%
\SNIP{SIGA-Paper-Statements:thm:idw-l24a-1}{%
\isa{{\isasymlbrakk}\isaconst{idw{\isacharunderscore}{\kern0pt}cl}\ \isavar{X}{\isacharsemicolon}{\kern0pt}\ \isavar{a}\ {\isasymin}\ \isavar{X}{\isasymrbrakk}\ {\isasymLongrightarrow}\ \isaconst{idw{\isacharunderscore}{\kern0pt}cl}\ {\isacharbraceleft}{\kern0pt}\isabound{y}{\isachardot}{\kern0pt}\ \isaconst{idw{\isacharunderscore}{\kern0pt}add}\ \isavar{a}\ \isabound{y}\ {\isasymin}\ \isavar{X}{\isacharbraceright}{\kern0pt}}%
}%
\SNIP{SIGA-Paper-Statements:thm:idw-l24b-0}{%
\isakeywordONE{thm}\isamarkupfalse%
\ idw{\isacharunderscore}{\kern0pt}l{\isadigit{2}}{\isadigit{4}}b%
\isanewline%
}%
\SNIP{SIGA-Paper-Statements:thm:idw-l24b-1}{%
\isa{{\isasymlbrakk}\isavar{a}\ {\isasymin}\ \isaconst{idw{\isacharunderscore}{\kern0pt}W}\ \isavar{v}{\isacharsemicolon}{\kern0pt}\ \isavar{b}\ {\isasymin}\ \isaconst{idw{\isacharunderscore}{\kern0pt}W}\ \isavar{v}{\isasymrbrakk}\ {\isasymLongrightarrow}\ \isaconst{idw{\isacharunderscore}{\kern0pt}add}\ \isavar{a}\ \isavar{b}\ {\isasymin}\ \isaconst{idw{\isacharunderscore}{\kern0pt}W}\ \isavar{v}}%
}%
\SNIP{SIGA-Paper-Statements:thm:idw-l25-1-0}{%
\isakeywordONE{thm}\isamarkupfalse%
\ idw{\isacharunderscore}{\kern0pt}l{\isadigit{2}}{\isadigit{5}}{\isacharunderscore}{\kern0pt}{\isadigit{1}}%
\isanewline%
}%
\SNIP{SIGA-Paper-Statements:thm:idw-l25-1-1}{%
\isa{{\isasymlbrakk}\isaconst{idw{\isacharunderscore}{\kern0pt}cl}\ \isavar{X}{\isacharsemicolon}{\kern0pt}\ \isavar{a}\ {\isasymin}\ \isavar{X}{\isasymrbrakk}\ {\isasymLongrightarrow}\ \isaconst{idw{\isacharunderscore}{\kern0pt}add}\ \isavar{a}\ {\isacharparenleft}{\kern0pt}\isaconst{WP}\ {\isacharparenleft}{\kern0pt}\isaconst{Some}\ {\isacharparenleft}{\kern0pt}\isaconst{Suc}\ \isavar{u}{\isacharparenright}{\kern0pt}{\isacharparenright}{\kern0pt}\ \isaconst{WZ}\ \isaconst{WZ}{\isacharparenright}{\kern0pt}\ {\isasymin}\ \isavar{X}}%
}%
\SNIP{SIGA-Paper-Statements:thm:idw-l25-0}{%
\isakeywordONE{thm}\isamarkupfalse%
\ idw{\isacharunderscore}{\kern0pt}l{\isadigit{2}}{\isadigit{5}}%
\isanewline%
}%
\SNIP{SIGA-Paper-Statements:thm:idw-l25-1}{%
\isa{\isaconst{idw{\isacharunderscore}{\kern0pt}cl}\ \isavar{X}\ {\isasymLongrightarrow}\ \isaconst{idw{\isacharunderscore}{\kern0pt}cl}\ {\isacharparenleft}{\kern0pt}\isaconst{idw{\isacharunderscore}{\kern0pt}bar}\ \isavar{X}{\isacharparenright}{\kern0pt}}%
}%
\SNIP{SIGA-Paper-Statements:thm:idw-l26-0}{%
\isakeywordONE{thm}\isamarkupfalse%
\ idw{\isacharunderscore}{\kern0pt}l{\isadigit{2}}{\isadigit{6}}%
\isanewline%
}%
\SNIP{SIGA-Paper-Statements:thm:idw-l26-1}{%
\isa{\isaconst{idw{\isacharunderscore}{\kern0pt}cl}\ \isaconst{idw{\isacharunderscore}{\kern0pt}Wst}}%
}%
\SNIP{SIGA-Paper-Statements:thm:idw-l27-0}{%
\isakeywordONE{thm}\isamarkupfalse%
\ idw{\isacharunderscore}{\kern0pt}l{\isadigit{2}}{\isadigit{7}}%
\isanewline%
}%
\SNIP{SIGA-Paper-Statements:thm:idw-l27-1}{%
\isa{\isaconst{idw{\isacharunderscore}{\kern0pt}cl}\ \isavar{X}\ {\isasymLongrightarrow}\ \isavar{a}\ {\isasymin}\ \isavar{X}}%
}%
\SNIP{SIGA-Paper-Statements:thm:idw-l28-0}{%
\isakeywordONE{thm}\isamarkupfalse%
\ idw{\isacharunderscore}{\kern0pt}l{\isadigit{2}}{\isadigit{8}}%
\isanewline%
}%
\SNIP{SIGA-Paper-Statements:thm:idw-l28-1}{%
\isa{\isaconst{idw{\isacharunderscore}{\kern0pt}T}\ {\isacharparenleft}{\kern0pt}\isaconst{Some}\ \isavar{v}{\isacharparenright}{\kern0pt}\ \isavar{a}\ {\isasymLongrightarrow}\ \isavar{a}\ {\isasymin}\ \isaconst{idw{\isacharunderscore}{\kern0pt}W}\ \isavar{v}}%
}%
\SNIP{SIGA-Paper-Statements:thm:idw-ti-0}{%
\isakeywordONE{thm}\isamarkupfalse%
\ idw{\isacharunderscore}{\kern0pt}ti%
\isanewline%
}%
\SNIP{SIGA-Paper-Statements:thm:idw-ti-1}{%
\isa{{\isacharparenleft}{\kern0pt}{\isasymAnd}\isabound{a}{\isachardot}{\kern0pt}\ {\isacharparenleft}{\kern0pt}{\isasymAnd}\isabound{z}{\isachardot}{\kern0pt}\ \isaconst{idw{\isacharunderscore}{\kern0pt}indom}\ \isabound{a}\ \isabound{z}\ {\isasymLongrightarrow}\ \isavar{P}\ {\isacharparenleft}{\kern0pt}\isaconst{b{\isadigit{8}}{\isadigit{7}}w{\isacharunderscore}{\kern0pt}fs}\ \isabound{a}\ \isabound{z}{\isacharparenright}{\kern0pt}{\isacharparenright}{\kern0pt}\ {\isasymLongrightarrow}\ \isavar{P}\ \isabound{a}{\isacharparenright}{\kern0pt}\ {\isasymLongrightarrow}\ \isavar{P}\ \isavar{a}}%
}%
\SNIP{SIGA-Paper-Statements:thm:idw-H-dom-0}{%
\isakeywordONE{thm}\isamarkupfalse%
\ idw{\isacharunderscore}{\kern0pt}H{\isacharunderscore}{\kern0pt}dom%
\isanewline%
}%
\SNIP{SIGA-Paper-Statements:thm:idw-H-dom-1}{%
\isa{\isaconst{idw{\isacharunderscore}{\kern0pt}T}\ {\isacharparenleft}{\kern0pt}\isaconst{Some}\ {\isadigit{0}}{\isacharparenright}{\kern0pt}\ \isavar{a}\ {\isasymLongrightarrow}\ \isaconst{b{\isadigit{8}}{\isadigit{7}}cw{\isacharunderscore}{\kern0pt}H{\isacharunderscore}{\kern0pt}dom}\ {\isacharparenleft}{\kern0pt}\isavar{a}{\isacharcomma}{\kern0pt}\ \isavar{n}{\isacharparenright}{\kern0pt}}%
}%
\SNIP{SIGA-Paper-Statements:thm:idw-c-None-0}{%
\isakeywordONE{thm}\isamarkupfalse%
\ idw{\isacharunderscore}{\kern0pt}c{\isacharunderscore}{\kern0pt}None%
\isanewline%
}%
\SNIP{SIGA-Paper-Statements:thm:idw-c-None-1}{%
\isa{\isaconst{idw{\isacharunderscore}{\kern0pt}c}\ \isaconst{None}\ \isavar{n}\ {\isacharequal}{\kern0pt}\ \isaconst{b{\isadigit{8}}{\isadigit{7}}cw{\isacharunderscore}{\kern0pt}c}\ \isavar{n}}%
}%
\SNIP{SIGA-Paper-Statements:thm:idw-l33-case1-0}{%
\isakeywordONE{thm}\isamarkupfalse%
\ idw{\isacharunderscore}{\kern0pt}l{\isadigit{3}}{\isadigit{3}}{\isacharunderscore}{\kern0pt}case{\isadigit{1}}%
\isanewline%
}%
\SNIP{SIGA-Paper-Statements:thm:idw-l33-case1-1}{%
\isa{\isaconst{idw{\isacharunderscore}{\kern0pt}le}\ \isavar{k}\ {\isacharparenleft}{\kern0pt}\isaconst{b{\isadigit{8}}{\isadigit{7}}w{\isacharunderscore}{\kern0pt}fs}\ {\isacharparenleft}{\kern0pt}\isaconst{WP}\ \isaconst{None}\ \isaconst{WZ}\ \isaconst{WZ}{\isacharparenright}{\kern0pt}\ {\isacharparenleft}{\kern0pt}\isaconst{b{\isadigit{8}}{\isadigit{7}}w{\isacharunderscore}{\kern0pt}num}\ \isavar{n}{\isacharparenright}{\kern0pt}{\isacharparenright}{\kern0pt}\ {\isacharparenleft}{\kern0pt}\isaconst{b{\isadigit{8}}{\isadigit{7}}w{\isacharunderscore}{\kern0pt}fs}\ {\isacharparenleft}{\kern0pt}\isaconst{WP}\ \isaconst{None}\ \isaconst{WZ}\ \isaconst{WZ}{\isacharparenright}{\kern0pt}\ {\isacharparenleft}{\kern0pt}\isaconst{b{\isadigit{8}}{\isadigit{7}}w{\isacharunderscore}{\kern0pt}num}\ {\isacharparenleft}{\kern0pt}\isaconst{Suc}\ \isavar{n}{\isacharparenright}{\kern0pt}{\isacharparenright}{\kern0pt}{\isacharparenright}{\kern0pt}}%
}%
\SNIP{SIGA-Paper-Statements:thm:idw-l35c-omega-0}{%
\isakeywordONE{thm}\isamarkupfalse%
\ idw{\isacharunderscore}{\kern0pt}l{\isadigit{3}}{\isadigit{5}}c{\isacharunderscore}{\kern0pt}omega%
\isanewline%
}%
\SNIP{SIGA-Paper-Statements:thm:idw-l35c-omega-1}{%
\isa{\isaconst{idw{\isacharunderscore}{\kern0pt}ll}\ {\isadigit{0}}\ {\isacharparenleft}{\kern0pt}\isaconst{WP}\ {\isacharparenleft}{\kern0pt}\isaconst{Some}\ {\isadigit{0}}{\isacharparenright}{\kern0pt}\ \isaconst{idw{\isacharunderscore}{\kern0pt}one}\ \isaconst{WZ}{\isacharparenright}{\kern0pt}\ {\isacharparenleft}{\kern0pt}\isaconst{WP}\ \isaconst{None}\ \isaconst{WZ}\ \isaconst{WZ}{\isacharparenright}{\kern0pt}}%
}%
\SNIP{SIGA-Paper-Statements:thm:idw-l35d-omega-0}{%
\isakeywordONE{thm}\isamarkupfalse%
\ idw{\isacharunderscore}{\kern0pt}l{\isadigit{3}}{\isadigit{5}}d{\isacharunderscore}{\kern0pt}omega%
\isanewline%
}%
\SNIP{SIGA-Paper-Statements:thm:idw-l35d-omega-1}{%
\isa{\isaconst{idw{\isacharunderscore}{\kern0pt}ll}\ \isavar{k}\ {\isacharparenleft}{\kern0pt}\isaconst{b{\isadigit{8}}{\isadigit{7}}w{\isacharunderscore}{\kern0pt}num}\ {\isacharparenleft}{\kern0pt}\isaconst{Suc}\ \isavar{k}{\isacharparenright}{\kern0pt}{\isacharparenright}{\kern0pt}\ {\isacharparenleft}{\kern0pt}\isaconst{WP}\ \isaconst{None}\ \isavar{a}\ \isaconst{WZ}{\isacharparenright}{\kern0pt}\isasep\isanewline
}%
\SNIP{SIGA-Paper-Statements:thm:idw-l35d-omega-2}{%
\isavar{k}\ {\isasymnoteq}\ {\isadigit{0}}\ {\isasymLongrightarrow}\ \isaconst{idw{\isacharunderscore}{\kern0pt}ll}\ \isavar{k}\ {\isacharparenleft}{\kern0pt}\isaconst{idw{\isacharunderscore}{\kern0pt}add}\ {\isacharparenleft}{\kern0pt}\isaconst{idw{\isacharunderscore}{\kern0pt}add}\ {\isacharparenleft}{\kern0pt}\isaconst{WP}\ \isaconst{None}\ \isavar{a}\ \isaconst{WZ}{\isacharparenright}{\kern0pt}\ {\isacharparenleft}{\kern0pt}\isaconst{b{\isadigit{8}}{\isadigit{7}}w{\isacharunderscore}{\kern0pt}num}\ \isavar{k}{\isacharparenright}{\kern0pt}{\isacharparenright}{\kern0pt}\ \isaconst{idw{\isacharunderscore}{\kern0pt}one}{\isacharparenright}{\kern0pt}\ {\isacharparenleft}{\kern0pt}\isaconst{WP}\ \isaconst{None}\ {\isacharparenleft}{\kern0pt}\isaconst{idw{\isacharunderscore}{\kern0pt}add}\ \isavar{a}\ \isaconst{idw{\isacharunderscore}{\kern0pt}one}{\isacharparenright}{\kern0pt}\ \isaconst{WZ}{\isacharparenright}{\kern0pt}}%
}%
\SNIP{SIGA-Paper-Statements:thm:idw-O5-step-0}{%
\isakeywordONE{thm}\isamarkupfalse%
\ idw{\isacharunderscore}{\kern0pt}O{\isadigit{5}}{\isacharunderscore}{\kern0pt}step%
\isanewline%
}%
\SNIP{SIGA-Paper-Statements:thm:idw-O5-step-1}{%
\isa{\isavar{u}\ {\isasymle}\ \isavar{j}\ {\isasymLongrightarrow}\ \isaconst{idw{\isacharunderscore}{\kern0pt}ll}\ \isavar{j}\ {\isacharparenleft}{\kern0pt}\isaconst{idw{\isacharunderscore}{\kern0pt}add}\ {\isacharparenleft}{\kern0pt}\isaconst{idw{\isacharunderscore}{\kern0pt}kb}\ \isavar{k}{\isacharparenright}{\kern0pt}\ {\isacharparenleft}{\kern0pt}\isaconst{WP}\ {\isacharparenleft}{\kern0pt}\isaconst{Some}\ {\isacharparenleft}{\kern0pt}\isaconst{Suc}\ \isavar{u}{\isacharparenright}{\kern0pt}{\isacharparenright}{\kern0pt}\ \isaconst{WZ}\ \isaconst{WZ}{\isacharparenright}{\kern0pt}{\isacharparenright}{\kern0pt}\ {\isacharparenleft}{\kern0pt}\isaconst{idw{\isacharunderscore}{\kern0pt}add}\ {\isacharparenleft}{\kern0pt}\isaconst{idw{\isacharunderscore}{\kern0pt}kb}\ \isavar{k}{\isacharparenright}{\kern0pt}\ {\isacharparenleft}{\kern0pt}\isaconst{WP}\ \isaconst{None}\ \isaconst{WZ}\ \isaconst{WZ}{\isacharparenright}{\kern0pt}{\isacharparenright}{\kern0pt}}%
}%
\SNIP{SIGA-Paper-Statements:thm:idw-O5-succ-0}{%
\isakeywordONE{thm}\isamarkupfalse%
\ idw{\isacharunderscore}{\kern0pt}O{\isadigit{5}}{\isacharunderscore}{\kern0pt}succ%
\isanewline%
}%
\SNIP{SIGA-Paper-Statements:thm:idw-O5-succ-1}{%
\isa{\isaconst{idw{\isacharunderscore}{\kern0pt}ll}\ {\isadigit{2}}\ {\isacharparenleft}{\kern0pt}\isaconst{idw{\isacharunderscore}{\kern0pt}add}\ {\isacharparenleft}{\kern0pt}\isaconst{idw{\isacharunderscore}{\kern0pt}kb}\ \isavar{k}{\isacharparenright}{\kern0pt}\ {\isacharparenleft}{\kern0pt}\isaconst{WP}\ \isaconst{None}\ \isaconst{WZ}\ \isaconst{WZ}{\isacharparenright}{\kern0pt}{\isacharparenright}{\kern0pt}\ {\isacharparenleft}{\kern0pt}\isaconst{idw{\isacharunderscore}{\kern0pt}kb}\ {\isacharparenleft}{\kern0pt}\isaconst{Suc}\ \isavar{k}{\isacharparenright}{\kern0pt}{\isacharparenright}{\kern0pt}}%
}%
\SNIP{SIGA-Paper-Statements:thm:idw-D01-kb-0}{%
\isakeywordONE{thm}\isamarkupfalse%
\ idw{\isacharunderscore}{\kern0pt}D{\isadigit{0}}{\isadigit{1}}{\isacharunderscore}{\kern0pt}kb%
\isanewline%
}%
\SNIP{SIGA-Paper-Statements:thm:idw-D01-kb-1}{%
\isa{\isaconst{idw{\isacharunderscore}{\kern0pt}ll}\ {\isadigit{0}}\ {\isacharparenleft}{\kern0pt}\isaconst{WP}\ {\isacharparenleft}{\kern0pt}\isaconst{Some}\ {\isadigit{0}}{\isacharparenright}{\kern0pt}\ \isaconst{idw{\isacharunderscore}{\kern0pt}one}\ \isaconst{WZ}{\isacharparenright}{\kern0pt}\ {\isacharparenleft}{\kern0pt}\isaconst{idw{\isacharunderscore}{\kern0pt}kb}\ \isavar{k}{\isacharparenright}{\kern0pt}}%
}%
\SNIP{SIGA-Paper-Statements:thm:idw-l36a-0}{%
\isakeywordONE{thm}\isamarkupfalse%
\ idw{\isacharunderscore}{\kern0pt}l{\isadigit{3}}{\isadigit{6}}a%
\isanewline%
}%
\SNIP{SIGA-Paper-Statements:thm:idw-l36a-1}{%
\isa{{\isasymlbrakk}\isaconst{idw{\isacharunderscore}{\kern0pt}T}\ {\isacharparenleft}{\kern0pt}\isaconst{Some}\ {\isadigit{0}}{\isacharparenright}{\kern0pt}\ \isavar{a}{\isacharsemicolon}{\kern0pt}\ \isavar{a}\ {\isasymnoteq}\ \isaconst{WZ}{\isasymrbrakk}\ {\isasymLongrightarrow}\ \isaconst{b{\isadigit{8}}{\isadigit{7}}cw{\isacharunderscore}{\kern0pt}H}\ \isavar{a}\ \isavar{n}\ {\isacharequal}{\kern0pt}\ {\isacharparenleft}{\kern0pt}LEAST\ \isabound{k}{\isachardot}{\kern0pt}\ \isavar{n}\ {\isacharless}{\kern0pt}\ \isabound{k}\ {\isasymand}\ \isaconst{b{\isadigit{8}}{\isadigit{7}}cw{\isacharunderscore}{\kern0pt}it}\ \isavar{a}\ \isavar{n}\ {\isacharparenleft}{\kern0pt}\isabound{k}\ {\isacharminus}{\kern0pt}\ \isavar{n}{\isacharparenright}{\kern0pt}\ {\isacharequal}{\kern0pt}\ \isaconst{WZ}{\isacharparenright}{\kern0pt}}%
}%
\SNIP{SIGA-Paper-Statements:thm:idw-l36b-0}{%
\isakeywordONE{thm}\isamarkupfalse%
\ idw{\isacharunderscore}{\kern0pt}l{\isadigit{3}}{\isadigit{6}}b%
\isanewline%
}%
\SNIP{SIGA-Paper-Statements:thm:idw-l36b-1}{%
\isa{{\isasymlbrakk}\isaconst{idw{\isacharunderscore}{\kern0pt}T}\ {\isacharparenleft}{\kern0pt}\isaconst{Some}\ {\isadigit{0}}{\isacharparenright}{\kern0pt}\ \isavar{a}{\isacharsemicolon}{\kern0pt}\ \isaconst{idw{\isacharunderscore}{\kern0pt}T}\ {\isacharparenleft}{\kern0pt}\isaconst{Some}\ {\isadigit{0}}{\isacharparenright}{\kern0pt}\ \isavar{b}{\isasymrbrakk}\ {\isasymLongrightarrow}\ \isaconst{b{\isadigit{8}}{\isadigit{7}}cw{\isacharunderscore}{\kern0pt}H}\ {\isacharparenleft}{\kern0pt}\isaconst{idw{\isacharunderscore}{\kern0pt}add}\ \isavar{a}\ \isavar{b}{\isacharparenright}{\kern0pt}\ \isavar{n}\ {\isacharequal}{\kern0pt}\ \isaconst{b{\isadigit{8}}{\isadigit{7}}cw{\isacharunderscore}{\kern0pt}H}\ \isavar{a}\ {\isacharparenleft}{\kern0pt}\isaconst{b{\isadigit{8}}{\isadigit{7}}cw{\isacharunderscore}{\kern0pt}H}\ \isavar{b}\ \isavar{n}{\isacharparenright}{\kern0pt}}%
}%
\SNIP{SIGA-Paper-Statements:thm:idw-l36c-0}{%
\isakeywordONE{thm}\isamarkupfalse%
\ idw{\isacharunderscore}{\kern0pt}l{\isadigit{3}}{\isadigit{6}}c%
\isanewline%
}%
\SNIP{SIGA-Paper-Statements:thm:idw-l36c-1}{%
\isa{\isaconst{idw{\isacharunderscore}{\kern0pt}T}\ {\isacharparenleft}{\kern0pt}\isaconst{Some}\ {\isadigit{0}}{\isacharparenright}{\kern0pt}\ \isavar{a}\ {\isasymLongrightarrow}\ \isaconst{b{\isadigit{8}}{\isadigit{7}}cw{\isacharunderscore}{\kern0pt}H}\ \isavar{a}\ \isavar{n}\ {\isacharless}{\kern0pt}\ \isaconst{b{\isadigit{8}}{\isadigit{7}}cw{\isacharunderscore}{\kern0pt}H}\ \isavar{a}\ {\isacharparenleft}{\kern0pt}\isaconst{Suc}\ \isavar{n}{\isacharparenright}{\kern0pt}}%
}%
\SNIP{SIGA-Paper-Statements:thm:idw-l36d-0}{%
\isakeywordONE{thm}\isamarkupfalse%
\ idw{\isacharunderscore}{\kern0pt}l{\isadigit{3}}{\isadigit{6}}d%
\isanewline%
}%
\SNIP{SIGA-Paper-Statements:thm:idw-l36d-1}{%
\isa{{\isasymlbrakk}\isaconst{idw{\isacharunderscore}{\kern0pt}T}\ {\isacharparenleft}{\kern0pt}\isaconst{Some}\ {\isadigit{0}}{\isacharparenright}{\kern0pt}\ \isavar{a}{\isacharsemicolon}{\kern0pt}\ \isaconst{idw{\isacharunderscore}{\kern0pt}ll}\ \isavar{k}\ \isavar{c}\ \isavar{a}{\isacharsemicolon}{\kern0pt}\ \isavar{k}\ {\isasymle}\ \isavar{n}{\isasymrbrakk}\ {\isasymLongrightarrow}\ \isaconst{b{\isadigit{8}}{\isadigit{7}}cw{\isacharunderscore}{\kern0pt}H}\ \isavar{c}\ \isavar{n}\ {\isacharless}{\kern0pt}\ \isaconst{b{\isadigit{8}}{\isadigit{7}}cw{\isacharunderscore}{\kern0pt}H}\ \isavar{a}\ \isavar{n}}%
}%
\SNIP{SIGA-Paper-Statements:thm:idw-l38a-0}{%
\isakeywordONE{thm}\isamarkupfalse%
\ idw{\isacharunderscore}{\kern0pt}l{\isadigit{3}}{\isadigit{8}}a%
\isanewline%
}%
\SNIP{SIGA-Paper-Statements:thm:idw-l38a-1}{%
\isa{{\isasymlbrakk}{\isadigit{1}}\ {\isasymle}\ \isavar{m}{\isacharsemicolon}{\kern0pt}\ {\isadigit{1}}\ {\isasymle}\ \isavar{n}{\isasymrbrakk}\ {\isasymLongrightarrow}\ \isaconst{b{\isadigit{8}}{\isadigit{7}}cw{\isacharunderscore}{\kern0pt}H}\ {\isacharparenleft}{\kern0pt}\isaconst{idw{\isacharunderscore}{\kern0pt}c}\ \isavar{v}\ \isavar{m}{\isacharparenright}{\kern0pt}\ {\isacharparenleft}{\kern0pt}{\isadigit{4}}\ {\isacharasterisk}{\kern0pt}\ \isavar{n}\ {\isacharplus}{\kern0pt}\ {\isadigit{6}}{\isacharparenright}{\kern0pt}\ {\isacharless}{\kern0pt}\ \isaconst{b{\isadigit{8}}{\isadigit{7}}cw{\isacharunderscore}{\kern0pt}H}\ {\isacharparenleft}{\kern0pt}\isaconst{idw{\isacharunderscore}{\kern0pt}c}\ \isavar{v}\ {\isacharparenleft}{\kern0pt}\isaconst{Suc}\ \isavar{m}{\isacharparenright}{\kern0pt}{\isacharparenright}{\kern0pt}\ \isavar{n}}%
}%
\SNIP{SIGA-Paper-Statements:thm:idw-l38b-0}{%
\isakeywordONE{thm}\isamarkupfalse%
\ idw{\isacharunderscore}{\kern0pt}l{\isadigit{3}}{\isadigit{8}}b%
\isanewline%
}%
\SNIP{SIGA-Paper-Statements:thm:idw-l38b-1}{%
\isa{\isaconst{Suc}\ \isavar{m}\ {\isasymle}\ \isavar{n}\ {\isasymLongrightarrow}\ \isaconst{b{\isadigit{8}}{\isadigit{7}}cw{\isacharunderscore}{\kern0pt}H}\ {\isacharparenleft}{\kern0pt}\isaconst{idw{\isacharunderscore}{\kern0pt}c}\ \isavar{v}\ \isavar{m}{\isacharparenright}{\kern0pt}\ \isavar{n}\ {\isacharless}{\kern0pt}\ \isaconst{b{\isadigit{8}}{\isadigit{7}}cw{\isacharunderscore}{\kern0pt}H}\ {\isacharparenleft}{\kern0pt}\isaconst{idw{\isacharunderscore}{\kern0pt}c}\ \isavar{v}\ \isavar{n}{\isacharparenright}{\kern0pt}\ {\isadigit{1}}}%
}%
\SNIP{SIGA-Paper-Statements:thm:idw-prv-def-0}{%
\isakeywordONE{thm}\isamarkupfalse%
\ idw{\isacharunderscore}{\kern0pt}prv{\isacharunderscore}{\kern0pt}def%
\isanewline%
}%
\SNIP{SIGA-Paper-Statements:thm:idw-prv-def-1}{%
\isa{\isaconst{idw{\isacharunderscore}{\kern0pt}prv}\ \isavar{A}\ {\isacharequal}{\kern0pt}\ {\isacharparenleft}{\kern0pt}\isaconst{idv{\isacharunderscore}{\kern0pt}cl}\ {\isadigit{0}}\ \isavar{A}\ {\isasymand}\ \isaconst{idv{\isacharunderscore}{\kern0pt}LID}\ \isavar{A}\ {\isasymand}\ {\isacharparenleft}{\kern0pt}{\isasymexists}\isabound{As}{\isachardot}{\kern0pt}\ {\isacharparenleft}{\kern0pt}{\isasymforall}\isabound{B}{\isasymin}\isaconst{set}\ \isabound{As}{\isachardot}{\kern0pt}\ \isaconst{idw{\isacharunderscore}{\kern0pt}ax}\ \isabound{B}{\isacharparenright}{\kern0pt}\ {\isasymand}\ \isaconst{idv{\isacharunderscore}{\kern0pt}pl{\isadigit{1}}}\ {\isacharparenleft}{\kern0pt}\isavar{A}\ {\isasymtriangleright}\ \isaconst{fset{\isacharunderscore}{\kern0pt}of{\isacharunderscore}{\kern0pt}list}\ {\isacharparenleft}{\kern0pt}\isaconst{map}\ \isaconst{idv{\isacharunderscore}{\kern0pt}neg}\ \isabound{As}{\isacharparenright}{\kern0pt}{\isacharparenright}{\kern0pt}{\isacharparenright}{\kern0pt}{\isacharparenright}{\kern0pt}}%
}%
\SNIP{SIGA-Paper-Statements:thm:idw-P2w-def-0}{%
\isakeywordONE{thm}\isamarkupfalse%
\ idw{\isacharunderscore}{\kern0pt}P{\isadigit{2}}w{\isacharunderscore}{\kern0pt}def%
\isanewline%
}%
\SNIP{SIGA-Paper-Statements:thm:idw-P2w-def-1}{%
\isa{\isaconst{idw{\isacharunderscore}{\kern0pt}P{\isadigit{2}}w}\ \isavar{A}\ \isavar{F}\ {\isacharequal}{\kern0pt}\ \isaconst{VAll}\ {\isacharparenleft}{\kern0pt}\isaconst{idv{\isacharunderscore}{\kern0pt}P{\isadigit{2}}T}\ \isavar{A}\ {\isacharparenleft}{\kern0pt}\isaconst{TV}\ {\isadigit{0}}{\isacharparenright}{\kern0pt}\ \isavar{F}{\isacharparenright}{\kern0pt}}%
}%
\SNIP{SIGA-Paper-Statements:thm:idv-P2T-def-0}{%
\isakeywordONE{thm}\isamarkupfalse%
\ idv{\isacharunderscore}{\kern0pt}P{\isadigit{2}}T{\isacharunderscore}{\kern0pt}def%
\isanewline%
}%
\SNIP{SIGA-Paper-Statements:thm:idv-P2T-def-1}{%
\isa{\isaconst{idv{\isacharunderscore}{\kern0pt}P{\isadigit{2}}T}\ \isavar{A}\ \isavar{s}\ \isavar{F}\ {\isacharequal}{\kern0pt}\ \isaconst{VOr}\ {\isacharparenleft}{\kern0pt}\isaconst{VEx}\ {\isacharparenleft}{\kern0pt}\isaconst{VAnd}\ {\isacharparenleft}{\kern0pt}\isaconst{idv{\isacharunderscore}{\kern0pt}AuT}\ \isavar{A}\ {\isacharparenleft}{\kern0pt}\isaconst{id{\isadigit{1}}{\isacharunderscore}{\kern0pt}tlift}\ {\isadigit{0}}\ \isavar{s}{\isacharparenright}{\kern0pt}\ \isavar{F}{\isacharparenright}{\kern0pt}\ {\isacharparenleft}{\kern0pt}\isaconst{idv{\isacharunderscore}{\kern0pt}neg}\ \isavar{F}{\isacharparenright}{\kern0pt}{\isacharparenright}{\kern0pt}{\isacharparenright}{\kern0pt}\ {\isacharparenleft}{\kern0pt}\isaconst{VAll}\ {\isacharparenleft}{\kern0pt}\isaconst{VOr}\ {\isacharparenleft}{\kern0pt}\isaconst{VNPA}\ \isavar{A}\ {\isacharparenleft}{\kern0pt}\isaconst{id{\isadigit{1}}{\isacharunderscore}{\kern0pt}tlift}\ {\isadigit{0}}\ \isavar{s}{\isacharparenright}{\kern0pt}\ {\isacharparenleft}{\kern0pt}\isaconst{TV}\ {\isadigit{0}}{\isacharparenright}{\kern0pt}{\isacharparenright}{\kern0pt}\ \isavar{F}{\isacharparenright}{\kern0pt}{\isacharparenright}{\kern0pt}}%
}%
\SNIP{SIGA-Paper-Statements:thm:idv-AuT-def-0}{%
\isakeywordONE{thm}\isamarkupfalse%
\ idv{\isacharunderscore}{\kern0pt}AuT{\isacharunderscore}{\kern0pt}def%
\isanewline%
}%
\SNIP{SIGA-Paper-Statements:thm:idv-AuT-def-1}{%
\isa{\isaconst{idv{\isacharunderscore}{\kern0pt}AuT}\ \isavar{A}\ \isavar{s}\ \isavar{F}\ {\isacharequal}{\kern0pt}\ \isaconst{idv{\isacharunderscore}{\kern0pt}opfm}\ {\isacharparenleft}{\kern0pt}\isaconst{idv{\isacharunderscore}{\kern0pt}appD}\ \isavar{F}{\isacharparenright}{\kern0pt}\ {\isacharparenleft}{\kern0pt}{\isasymlambda}\isabound{j}\ \isabound{t}{\isachardot}{\kern0pt}\ \isaconst{idv{\isacharunderscore}{\kern0pt}neg}\ {\isacharparenleft}{\kern0pt}\isaconst{idv{\isacharunderscore}{\kern0pt}appD}\ \isavar{F}\ \isabound{j}\ \isabound{t}{\isacharparenright}{\kern0pt}{\isacharparenright}{\kern0pt}\ {\isacharparenleft}{\kern0pt}{\isasymlambda}\isabound{j}{\isachardot}{\kern0pt}\ \isaconst{VPl}\ \isavar{A}\ {\isacharparenleft}{\kern0pt}\isaconst{idv{\isacharunderscore}{\kern0pt}tssub}\ {\isacharparenleft}{\kern0pt}{\isasymlambda}\isabound{i}{\isachardot}{\kern0pt}\ \isaconst{TV}\ {\isacharparenleft}{\kern0pt}\isabound{i}\ {\isacharplus}{\kern0pt}\ \isabound{j}{\isacharparenright}{\kern0pt}{\isacharparenright}{\kern0pt}\ \isavar{s}{\isacharparenright}{\kern0pt}{\isacharparenright}{\kern0pt}\ {\isacharparenleft}{\kern0pt}{\isasymlambda}\isabound{j}{\isachardot}{\kern0pt}\ \isaconst{VNPl}\ \isavar{A}\ {\isacharparenleft}{\kern0pt}\isaconst{idv{\isacharunderscore}{\kern0pt}tssub}\ {\isacharparenleft}{\kern0pt}{\isasymlambda}\isabound{i}{\isachardot}{\kern0pt}\ \isaconst{TV}\ {\isacharparenleft}{\kern0pt}\isabound{i}\ {\isacharplus}{\kern0pt}\ \isabound{j}{\isacharparenright}{\kern0pt}{\isacharparenright}{\kern0pt}\ \isavar{s}{\isacharparenright}{\kern0pt}{\isacharparenright}{\kern0pt}\ {\isadigit{0}}\ {\isacharparenleft}{\kern0pt}\isaconst{idv{\isacharunderscore}{\kern0pt}opssub}\ {\isacharparenleft}{\kern0pt}{\isasymlambda}\isabound{i}{\isachardot}{\kern0pt}\ if\ \isabound{i}\ {\isacharequal}{\kern0pt}\ {\isadigit{1}}\ then\ \isavar{s}\ else\ \isaconst{TV}\ \isabound{i}{\isacharparenright}{\kern0pt}\ \isavar{A}{\isacharparenright}{\kern0pt}}%
}%
\SNIP{SIGA-Paper-Statements:thm:idw-ax-0}{%
\isakeywordONE{thm}\isamarkupfalse%
\ idw{\isacharunderscore}{\kern0pt}ax{\isachardot}{\kern0pt}intros%
\isanewline%
}%
\SNIP{SIGA-Paper-Statements:thm:idw-ax-1}{%
\isa{{\isasymlbrakk}\isaconst{idv{\isacharunderscore}{\kern0pt}qfT}\ \isavar{C}{\isacharsemicolon}{\kern0pt}\ \isaconst{idv{\isacharunderscore}{\kern0pt}cl}\ \isavar{k}\ \isavar{C}{\isasymrbrakk}\ {\isasymLongrightarrow}\ \isaconst{idw{\isacharunderscore}{\kern0pt}ax}\ {\isacharparenleft}{\kern0pt}\isaconst{idv{\isacharunderscore}{\kern0pt}allc}\ \isavar{k}\ \isavar{C}{\isacharparenright}{\kern0pt}\isasep\isanewline
}%
\SNIP{SIGA-Paper-Statements:thm:idw-ax-2}{%
{\isasymlbrakk}\isaconst{idv{\isacharunderscore}{\kern0pt}LID}\ \isavar{F}{\isacharsemicolon}{\kern0pt}\ \isaconst{idv{\isacharunderscore}{\kern0pt}cl}\ {\isacharparenleft}{\kern0pt}\isaconst{Suc}\ \isavar{m}{\isacharparenright}{\kern0pt}\ \isavar{F}{\isasymrbrakk}\ {\isasymLongrightarrow}\ \isaconst{idw{\isacharunderscore}{\kern0pt}ax}\ {\isacharparenleft}{\kern0pt}\isaconst{idv{\isacharunderscore}{\kern0pt}allc}\ \isavar{m}\ {\isacharparenleft}{\kern0pt}\isaconst{idv{\isacharunderscore}{\kern0pt}ind}\ \isavar{F}{\isacharparenright}{\kern0pt}{\isacharparenright}{\kern0pt}\isasep\isanewline
}%
\SNIP{SIGA-Paper-Statements:thm:idw-ax-3}{%
\isaconst{idv{\isacharunderscore}{\kern0pt}opwf}\ \isavar{A}\ {\isasymLongrightarrow}\ \isaconst{idw{\isacharunderscore}{\kern0pt}ax}\ {\isacharparenleft}{\kern0pt}\isaconst{idv{\isacharunderscore}{\kern0pt}P{\isadigit{1}}}\ \isavar{A}{\isacharparenright}{\kern0pt}\isasep\isanewline
}%
\SNIP{SIGA-Paper-Statements:thm:idw-ax-4}{%
{\isasymlbrakk}\isaconst{idv{\isacharunderscore}{\kern0pt}opwf}\ \isavar{A}{\isacharsemicolon}{\kern0pt}\ \isaconst{idv{\isacharunderscore}{\kern0pt}LID}\ \isavar{G}{\isacharsemicolon}{\kern0pt}\ \isaconst{idv{\isacharunderscore}{\kern0pt}cl}\ {\isacharparenleft}{\kern0pt}\isaconst{Suc}\ {\isacharparenleft}{\kern0pt}\isaconst{Suc}\ \isavar{m}{\isacharparenright}{\kern0pt}{\isacharparenright}{\kern0pt}\ \isavar{G}{\isasymrbrakk}\ {\isasymLongrightarrow}\ \isaconst{idw{\isacharunderscore}{\kern0pt}ax}\ {\isacharparenleft}{\kern0pt}\isaconst{idv{\isacharunderscore}{\kern0pt}allc}\ \isavar{m}\ {\isacharparenleft}{\kern0pt}\isaconst{idw{\isacharunderscore}{\kern0pt}P{\isadigit{2}}w}\ \isavar{A}\ \isavar{G}{\isacharparenright}{\kern0pt}{\isacharparenright}{\kern0pt}\isasep\isanewline
}%
\SNIP{SIGA-Paper-Statements:thm:idw-ax-5}{%
\isaconst{idv{\isacharunderscore}{\kern0pt}opwf}\ \isavar{A}\ {\isasymLongrightarrow}\ \isaconst{idw{\isacharunderscore}{\kern0pt}ax}\ {\isacharparenleft}{\kern0pt}\isaconst{idv{\isacharunderscore}{\kern0pt}Pl}\ \isavar{A}{\isacharparenright}{\kern0pt}\isasep\isanewline
}%
\SNIP{SIGA-Paper-Statements:thm:idw-ax-6}{%
{\isasymlbrakk}\isaconst{idv{\isacharunderscore}{\kern0pt}opwf}\ \isavar{A}{\isacharsemicolon}{\kern0pt}\ \isavar{B}\ {\isasymin}\ {\isacharbraceleft}{\kern0pt}\isaconst{idv{\isacharunderscore}{\kern0pt}E{\isadigit{1}}}\ \isavar{A}{\isacharcomma}{\kern0pt}\ \isaconst{idv{\isacharunderscore}{\kern0pt}E{\isadigit{2}}}\ \isavar{A}{\isacharcomma}{\kern0pt}\ \isaconst{idv{\isacharunderscore}{\kern0pt}E{\isadigit{3}}}\ \isavar{A}{\isacharcomma}{\kern0pt}\ \isaconst{idv{\isacharunderscore}{\kern0pt}E{\isadigit{4}}}\ \isavar{A}{\isacharcomma}{\kern0pt}\ \isaconst{idv{\isacharunderscore}{\kern0pt}E{\isadigit{5}}}\ \isavar{A}{\isacharbraceright}{\kern0pt}{\isasymrbrakk}\ {\isasymLongrightarrow}\ \isaconst{idw{\isacharunderscore}{\kern0pt}ax}\ \isavar{B}}%
}%
\SNIP{SIGA-Paper-Statements:thm:idw-inst-P2T-0}{%
\isakeywordONE{thm}\isamarkupfalse%
\ idw{\isacharunderscore}{\kern0pt}inst{\isacharunderscore}{\kern0pt}P{\isadigit{2}}T%
\isanewline%
}%
\SNIP{SIGA-Paper-Statements:thm:idw-inst-P2T-1}{%
\isa{\isaconst{idv{\isacharunderscore}{\kern0pt}opwf}\ \isavar{A}\ {\isasymLongrightarrow}\ \isaconst{idv{\isacharunderscore}{\kern0pt}inst}\ {\isacharparenleft}{\kern0pt}\isaconst{id{\isadigit{1}}{\isacharunderscore}{\kern0pt}num}\ \isavar{u}{\isacharparenright}{\kern0pt}\ {\isacharparenleft}{\kern0pt}\isaconst{idv{\isacharunderscore}{\kern0pt}P{\isadigit{2}}T}\ \isavar{A}\ {\isacharparenleft}{\kern0pt}\isaconst{TV}\ {\isadigit{0}}{\isacharparenright}{\kern0pt}\ \isavar{G}{\isacharparenright}{\kern0pt}\ {\isacharequal}{\kern0pt}\ \isaconst{idv{\isacharunderscore}{\kern0pt}P{\isadigit{2}}}\ \isavar{A}\ \isavar{u}\ {\isacharparenleft}{\kern0pt}\isaconst{idv{\isacharunderscore}{\kern0pt}ssub}\ {\isacharparenleft}{\kern0pt}\isaconst{idw{\isacharunderscore}{\kern0pt}yu}\ \isavar{u}{\isacharparenright}{\kern0pt}\ \isavar{G}{\isacharparenright}{\kern0pt}}%
}%
\SNIP{SIGA-Paper-Statements:thm:idw-prv-cuts-0}{%
\isakeywordONE{thm}\isamarkupfalse%
\ idw{\isacharunderscore}{\kern0pt}prv{\isacharunderscore}{\kern0pt}cuts%
\isanewline%
}%
\SNIP{SIGA-Paper-Statements:thm:idw-prv-cuts-1}{%
\isa{{\isasymlbrakk}{\isasymforall}\isabound{B}{\isasymin}\isaconst{set}\ \isavar{Bs}{\isachardot}{\kern0pt}\ \isaconst{idw{\isacharunderscore}{\kern0pt}prv}\ \isabound{B}{\isacharsemicolon}{\kern0pt}\ \isaconst{idv{\isacharunderscore}{\kern0pt}cl}\ {\isadigit{0}}\ \isavar{A}{\isacharsemicolon}{\kern0pt}\ \isaconst{idv{\isacharunderscore}{\kern0pt}LID}\ \isavar{A}{\isacharsemicolon}{\kern0pt}\ {\isasymforall}\isabound{C}{\isasymin}\isaconst{set}\ \isavar{Cs}{\isachardot}{\kern0pt}\ \isaconst{idw{\isacharunderscore}{\kern0pt}ax}\ \isabound{C}{\isacharsemicolon}{\kern0pt}\ \isaconst{idv{\isacharunderscore}{\kern0pt}pl{\isadigit{1}}}\ {\isacharparenleft}{\kern0pt}\isavar{A}\ {\isasymtriangleright}\ \isaconst{fset{\isacharunderscore}{\kern0pt}of{\isacharunderscore}{\kern0pt}list}\ {\isacharparenleft}{\kern0pt}\isaconst{map}\ \isaconst{idv{\isacharunderscore}{\kern0pt}neg}\ {\isacharparenleft}{\kern0pt}\isavar{Bs}\ {\isacharat}{\kern0pt}\ \isavar{Cs}{\isacharparenright}{\kern0pt}{\isacharparenright}{\kern0pt}{\isacharparenright}{\kern0pt}{\isasymrbrakk}\ {\isasymLongrightarrow}\ \isaconst{idw{\isacharunderscore}{\kern0pt}prv}\ \isavar{A}}%
}%
\SNIP{SIGA-Paper-Statements:thm:idw-prv-of-ax-0}{%
\isakeywordONE{thm}\isamarkupfalse%
\ idw{\isacharunderscore}{\kern0pt}prv{\isacharunderscore}{\kern0pt}of{\isacharunderscore}{\kern0pt}ax%
\isanewline%
}%
\SNIP{SIGA-Paper-Statements:thm:idw-prv-of-ax-1}{%
\isa{\isaconst{idv{\isacharunderscore}{\kern0pt}ax}\ \isavar{v}\ \isavar{B}\ {\isasymLongrightarrow}\ \isaconst{idw{\isacharunderscore}{\kern0pt}prv}\ \isavar{B}}%
}%
\SNIP{SIGA-Paper-Statements:thm:idw-prv-of-idv-0}{%
\isakeywordONE{thm}\isamarkupfalse%
\ idw{\isacharunderscore}{\kern0pt}prv{\isacharunderscore}{\kern0pt}of{\isacharunderscore}{\kern0pt}idv%
\isanewline%
}%
\SNIP{SIGA-Paper-Statements:thm:idw-prv-of-idv-1}{%
\isa{\isaconst{idv{\isacharunderscore}{\kern0pt}prv}\ \isavar{v}\ \isavar{A}\ {\isasymLongrightarrow}\ \isaconst{idw{\isacharunderscore}{\kern0pt}prv}\ \isavar{A}}%
}%
\SNIP{SIGA-Paper-Statements:thm:idw-ax-sent-0}{%
\isakeywordONE{thm}\isamarkupfalse%
\ idw{\isacharunderscore}{\kern0pt}ax{\isacharunderscore}{\kern0pt}sent%
\isanewline%
}%
\SNIP{SIGA-Paper-Statements:thm:idw-ax-sent-1}{%
\isa{\isaconst{idw{\isacharunderscore}{\kern0pt}ax}\ \isavar{B}\ {\isasymLongrightarrow}\ \isaconst{idv{\isacharunderscore}{\kern0pt}cl}\ {\isadigit{0}}\ \isavar{B}}%
}%
\SNIP{SIGA-Paper-Statements:thm:idw-ax-new-0}{%
\isakeywordONE{thm}\isamarkupfalse%
\ idw{\isacharunderscore}{\kern0pt}ax{\isacharunderscore}{\kern0pt}new%
\isanewline%
}%
\SNIP{SIGA-Paper-Statements:thm:idw-ax-new-1}{%
\isa{{\isasymnot}\ \isaconst{idv{\isacharunderscore}{\kern0pt}ax}\ \isavar{v}\ {\isacharparenleft}{\kern0pt}\isaconst{idw{\isacharunderscore}{\kern0pt}P{\isadigit{2}}w}\ \isavar{A}\ \isavar{G}{\isacharparenright}{\kern0pt}}%
}%
\SNIP{SIGA-Paper-Statements:thm:idw-ax-new-ctrl-0}{%
\isakeywordONE{thm}\isamarkupfalse%
\ idw{\isacharunderscore}{\kern0pt}ax{\isacharunderscore}{\kern0pt}new{\isacharunderscore}{\kern0pt}ctrl%
\isanewline%
}%
\SNIP{SIGA-Paper-Statements:thm:idw-ax-new-ctrl-1}{%
\isa{{\isasymexists}\isabound{B}{\isachardot}{\kern0pt}\ \isaconst{idw{\isacharunderscore}{\kern0pt}ax}\ \isabound{B}\ {\isasymand}\ {\isacharparenleft}{\kern0pt}{\isasymforall}\isabound{v}{\isachardot}{\kern0pt}\ {\isasymnot}\ \isaconst{idv{\isacharunderscore}{\kern0pt}ax}\ \isabound{v}\ \isabound{B}{\isacharparenright}{\kern0pt}}%
}%
\SNIP{SIGA-Paper-Statements:thm:idw-Dw-def-0}{%
\isakeywordONE{thm}\isamarkupfalse%
\ idw{\isacharunderscore}{\kern0pt}Dw{\isacharunderscore}{\kern0pt}def%
\isanewline%
}%
\SNIP{SIGA-Paper-Statements:thm:idw-Dw-def-1}{%
\isa{\isaconst{idw{\isacharunderscore}{\kern0pt}Dw}\ {\isacharequal}{\kern0pt}\ \isaconst{idw{\isacharunderscore}{\kern0pt}Dp}\ \isaconst{idw{\isacharunderscore}{\kern0pt}Dn}\ {\isacharparenleft}{\kern0pt}{\isasymlambda}{\isacharunderscore}{\kern0pt}{\isachardot}{\kern0pt}\ \isaconst{True}{\isacharparenright}{\kern0pt}}%
}%
\SNIP{SIGA-Paper-Statements:thm:idw-Do-def-0}{%
\isakeywordONE{thm}\isamarkupfalse%
\ idw{\isacharunderscore}{\kern0pt}Do{\isacharunderscore}{\kern0pt}def%
\isanewline%
}%
\SNIP{SIGA-Paper-Statements:thm:idw-Do-def-1}{%
\isa{\isaconst{idw{\isacharunderscore}{\kern0pt}Do}\ \isavar{v}\ {\isacharequal}{\kern0pt}\ \isaconst{idw{\isacharunderscore}{\kern0pt}Dp}\ \isaconst{idw{\isacharunderscore}{\kern0pt}Dn}\ {\isacharparenleft}{\kern0pt}{\isasymlambda}\isabound{w}{\isachardot}{\kern0pt}\ \isaconst{otw{\isacharunderscore}{\kern0pt}lvlt}\ {\isacharparenleft}{\kern0pt}\isaconst{Some}\ \isabound{w}{\isacharparenright}{\kern0pt}\ \isavar{v}{\isacharparenright}{\kern0pt}}%
}%
\SNIP{SIGA-Paper-Statements:thm:idw-Dn-def-0}{%
\isakeywordONE{thm}\isamarkupfalse%
\ idw{\isacharunderscore}{\kern0pt}Dn{\isacharunderscore}{\kern0pt}def%
\isanewline%
}%
\SNIP{SIGA-Paper-Statements:thm:idw-Dn-def-1}{%
\isa{\isaconst{idw{\isacharunderscore}{\kern0pt}Dn}\ \isavar{v}\ {\isacharequal}{\kern0pt}\ \isaconst{idw{\isacharunderscore}{\kern0pt}Dp}\ {\isacharparenleft}{\kern0pt}\isaconst{idw{\isacharunderscore}{\kern0pt}Lo}\ \isavar{v}{\isacharparenright}{\kern0pt}\ {\isacharparenleft}{\kern0pt}{\isasymlambda}\isabound{w}{\isachardot}{\kern0pt}\ \isabound{w}\ {\isacharless}{\kern0pt}\ \isavar{v}{\isacharparenright}{\kern0pt}}%
}%
\SNIP{SIGA-Paper-Statements:thm:idw-Dn-unf-0}{%
\isakeywordONE{thm}\isamarkupfalse%
\ idw{\isacharunderscore}{\kern0pt}Dn{\isacharunderscore}{\kern0pt}unf%
\isanewline%
}%
\SNIP{SIGA-Paper-Statements:thm:idw-Dn-unf-1}{%
\isa{\isaconst{idw{\isacharunderscore}{\kern0pt}Dn}\ \isavar{v}\ {\isacharequal}{\kern0pt}\ \isaconst{idw{\isacharunderscore}{\kern0pt}Dp}\ \isaconst{idw{\isacharunderscore}{\kern0pt}Dn}\ {\isacharparenleft}{\kern0pt}{\isasymlambda}\isabound{w}{\isachardot}{\kern0pt}\ \isabound{w}\ {\isacharless}{\kern0pt}\ \isavar{v}{\isacharparenright}{\kern0pt}}%
}%
\SNIP{SIGA-Paper-Statements:thm:idw-Dw-unf-0}{%
\isakeywordONE{thm}\isamarkupfalse%
\ idw{\isacharunderscore}{\kern0pt}Dw{\isacharunderscore}{\kern0pt}unf%
\isanewline%
}%
\SNIP{SIGA-Paper-Statements:thm:idw-Dw-unf-1}{%
\isa{\isaconst{idw{\isacharunderscore}{\kern0pt}Dw}\ {\isacharequal}{\kern0pt}\ \isaconst{idw{\isacharunderscore}{\kern0pt}Dp}\ \isaconst{idw{\isacharunderscore}{\kern0pt}Dn}\ {\isacharparenleft}{\kern0pt}{\isasymlambda}{\isacharunderscore}{\kern0pt}{\isachardot}{\kern0pt}\ \isaconst{True}{\isacharparenright}{\kern0pt}}%
}%
\SNIP{SIGA-Paper-Statements:thm:idw-cstage-0}{%
\isakeywordONE{thm}\isamarkupfalse%
\ idw{\isacharunderscore}{\kern0pt}cstage%
\isanewline%
}%
\SNIP{SIGA-Paper-Statements:thm:idw-cstage-1}{%
\isa{\isaconst{idw{\isacharunderscore}{\kern0pt}T}\ {\isacharparenleft}{\kern0pt}\isaconst{Some}\ \isavar{u}{\isacharparenright}{\kern0pt}\ \isavar{a}\ {\isasymLongrightarrow}\ \isaconst{idw{\isacharunderscore}{\kern0pt}Dw}\ \isavar{a}\ \isavar{m}\ \isavar{{\isasymGamma}}\ {\isacharequal}{\kern0pt}\ \isaconst{idw{\isacharunderscore}{\kern0pt}Dn}\ \isavar{u}\ \isavar{a}\ \isavar{m}\ \isavar{{\isasymGamma}}}%
}%
\SNIP{SIGA-Paper-Statements:thm:idw-Dw-Om-0}{%
\isakeywordONE{thm}\isamarkupfalse%
\ idw{\isacharunderscore}{\kern0pt}Dw{\isacharunderscore}{\kern0pt}Om%
\isanewline%
}%
\SNIP{SIGA-Paper-Statements:thm:idw-Dw-Om-1}{%
\isa{{\isasymlbrakk}\isaconst{b{\isadigit{8}}{\isadigit{7}}w{\isacharunderscore}{\kern0pt}dom}\ \isavar{a}\ {\isacharequal}{\kern0pt}\ \isaconst{DT}\ \isavar{u}{\isacharsemicolon}{\kern0pt}\ \isaconst{idw{\isacharunderscore}{\kern0pt}Dw}\ {\isacharparenleft}{\kern0pt}\isaconst{b{\isadigit{8}}{\isadigit{7}}w{\isacharunderscore}{\kern0pt}fs}\ \isavar{a}\ {\isacharparenleft}{\kern0pt}\isaconst{b{\isadigit{8}}{\isadigit{7}}w{\isacharunderscore}{\kern0pt}num}\ {\isadigit{1}}{\isacharparenright}{\kern0pt}{\isacharparenright}{\kern0pt}\ \isavar{m}\ {\isacharparenleft}{\kern0pt}\isaconst{VPA}\ \isavar{A}\ {\isacharparenleft}{\kern0pt}\isaconst{id{\isadigit{1}}{\isacharunderscore}{\kern0pt}num}\ \isavar{u}{\isacharparenright}{\kern0pt}\ {\isacharparenleft}{\kern0pt}\isaconst{id{\isadigit{1}}{\isacharunderscore}{\kern0pt}num}\ \isavar{n}{\isacharparenright}{\kern0pt}\ {\isasymtriangleright}\ \isavar{{\isasymGamma}}{\isacharparenright}{\kern0pt}{\isacharsemicolon}{\kern0pt}\ {\isasymAnd}\isabound{z}\ \isabound{{\isasymDelta}}{\isachardot}{\kern0pt}\ {\isasymlbrakk}\isaconst{idw{\isacharunderscore}{\kern0pt}T}\ {\isacharparenleft}{\kern0pt}\isaconst{Some}\ \isavar{u}{\isacharparenright}{\kern0pt}\ \isabound{z}{\isacharsemicolon}{\kern0pt}\ {\isasymforall}\isabound{B}{\isacharbar}{\kern0pt}{\isasymin}{\isacharbar}{\kern0pt}\isabound{{\isasymDelta}}{\isachardot}{\kern0pt}\ \isaconst{idv{\isacharunderscore}{\kern0pt}cl}\ {\isadigit{0}}\ \isabound{B}\ {\isasymand}\ \isaconst{idv{\isacharunderscore}{\kern0pt}pos}\ \isavar{u}\ \isabound{B}{\isacharsemicolon}{\kern0pt}\ \isaconst{idw{\isacharunderscore}{\kern0pt}Dn}\ \isavar{u}\ \isabound{z}\ {\isadigit{1}}\ {\isacharparenleft}{\kern0pt}\isaconst{VPA}\ \isavar{A}\ {\isacharparenleft}{\kern0pt}\isaconst{id{\isadigit{1}}{\isacharunderscore}{\kern0pt}num}\ \isavar{u}{\isacharparenright}{\kern0pt}\ {\isacharparenleft}{\kern0pt}\isaconst{id{\isadigit{1}}{\isacharunderscore}{\kern0pt}num}\ \isavar{n}{\isacharparenright}{\kern0pt}\ {\isasymtriangleright}\ \isabound{{\isasymDelta}}{\isacharparenright}{\kern0pt}{\isasymrbrakk}\ {\isasymLongrightarrow}\ \isaconst{idw{\isacharunderscore}{\kern0pt}Dw}\ {\isacharparenleft}{\kern0pt}\isaconst{b{\isadigit{8}}{\isadigit{7}}w{\isacharunderscore}{\kern0pt}fs}\ \isavar{a}\ \isabound{z}{\isacharparenright}{\kern0pt}\ \isavar{m}\ {\isacharparenleft}{\kern0pt}\isabound{{\isasymDelta}}\ {\isacharbar}{\kern0pt}{\isasymunion}{\isacharbar}{\kern0pt}\ \isavar{{\isasymGamma}}{\isacharparenright}{\kern0pt}{\isasymrbrakk}\ {\isasymLongrightarrow}\ \isaconst{idw{\isacharunderscore}{\kern0pt}Dw}\ \isavar{a}\ \isavar{m}\ \isavar{{\isasymGamma}}}%
}%
\SNIP{SIGA-Paper-Statements:thm:idw-Do-Some-0}{%
\isakeywordONE{thm}\isamarkupfalse%
\ idw{\isacharunderscore}{\kern0pt}Do{\isacharunderscore}{\kern0pt}Some%
\isanewline%
}%
\SNIP{SIGA-Paper-Statements:thm:idw-Do-Some-1}{%
\isa{\isaconst{idw{\isacharunderscore}{\kern0pt}Dlo}\ \isavar{n}\ {\isacharequal}{\kern0pt}\ \isaconst{idw{\isacharunderscore}{\kern0pt}Dn}\ \isavar{n}}%
}%
\SNIP{SIGA-Paper-Statements:thm:idw-Do-None-0}{%
\isakeywordONE{thm}\isamarkupfalse%
\ idw{\isacharunderscore}{\kern0pt}Do{\isacharunderscore}{\kern0pt}None%
\isanewline%
}%
\SNIP{SIGA-Paper-Statements:thm:idw-Do-None-1}{%
\isa{\isaconst{idw{\isacharunderscore}{\kern0pt}Do}\ \isaconst{None}\ {\isacharequal}{\kern0pt}\ \isaconst{idw{\isacharunderscore}{\kern0pt}Dw}}%
}%
\SNIP{SIGA-Paper-Statements:thm:idw-D-unf-0}{%
\isakeywordONE{thm}\isamarkupfalse%
\ idw{\isacharunderscore}{\kern0pt}D{\isacharunderscore}{\kern0pt}unf%
\isanewline%
}%
\SNIP{SIGA-Paper-Statements:thm:idw-D-unf-1}{%
\isa{\isaconst{idw{\isacharunderscore}{\kern0pt}Do}\ \isavar{v}\ {\isacharequal}{\kern0pt}\ \isaconst{idw{\isacharunderscore}{\kern0pt}Dp}\ \isaconst{idw{\isacharunderscore}{\kern0pt}Dlo}\ {\isacharparenleft}{\kern0pt}{\isasymlambda}\isabound{w}{\isachardot}{\kern0pt}\ \isaconst{otw{\isacharunderscore}{\kern0pt}lvlt}\ {\isacharparenleft}{\kern0pt}\isaconst{Some}\ \isabound{w}{\isacharparenright}{\kern0pt}\ \isavar{v}{\isacharparenright}{\kern0pt}}%
}%
\SNIP{SIGA-Paper-Statements:thm:idw-l41a-0}{%
\isakeywordONE{thm}\isamarkupfalse%
\ idw{\isacharunderscore}{\kern0pt}l{\isadigit{4}}{\isadigit{1}}a%
\isanewline%
}%
\SNIP{SIGA-Paper-Statements:thm:idw-l41a-1}{%
\isa{{\isasymlbrakk}\isaconst{idw{\isacharunderscore}{\kern0pt}ll}\ {\isacharparenleft}{\kern0pt}\isaconst{idv{\isacharunderscore}{\kern0pt}kG}\ \isavar{{\isasymGamma}}{\isacharparenright}{\kern0pt}\ \isavar{c}\ \isavar{a}{\isacharsemicolon}{\kern0pt}\ \isavar{{\isasymGamma}}\ {\isacharbar}{\kern0pt}{\isasymsubseteq}{\isacharbar}{\kern0pt}\ \isavar{{\isasymDelta}}{\isasymrbrakk}\ {\isasymLongrightarrow}\ \isaconst{idw{\isacharunderscore}{\kern0pt}ll}\ {\isacharparenleft}{\kern0pt}\isaconst{idv{\isacharunderscore}{\kern0pt}kG}\ \isavar{{\isasymDelta}}{\isacharparenright}{\kern0pt}\ \isavar{c}\ \isavar{a}}%
}%
\SNIP{SIGA-Paper-Statements:thm:idw-l42a-0}{%
\isakeywordONE{thm}\isamarkupfalse%
\ idw{\isacharunderscore}{\kern0pt}l{\isadigit{4}}{\isadigit{2}}a%
\isanewline%
}%
\SNIP{SIGA-Paper-Statements:thm:idw-l42a-1}{%
\isa{{\isasymlbrakk}\isaconst{idw{\isacharunderscore}{\kern0pt}Do}\ \isavar{v}\ \isavar{a}\ \isavar{m}\ \isavar{{\isasymGamma}}{\isacharsemicolon}{\kern0pt}\ \isavar{m}\ {\isasymle}\ \isavar{k}{\isacharsemicolon}{\kern0pt}\ \isavar{{\isasymGamma}}\ {\isacharbar}{\kern0pt}{\isasymsubseteq}{\isacharbar}{\kern0pt}\ \isavar{{\isasymDelta}}{\isasymrbrakk}\ {\isasymLongrightarrow}\ \isaconst{idw{\isacharunderscore}{\kern0pt}Do}\ \isavar{v}\ \isavar{a}\ \isavar{k}\ \isavar{{\isasymDelta}}}%
}%
\SNIP{SIGA-Paper-Statements:thm:idw-l42b-0}{%
\isakeywordONE{thm}\isamarkupfalse%
\ idw{\isacharunderscore}{\kern0pt}l{\isadigit{4}}{\isadigit{2}}b%
\isanewline%
}%
\SNIP{SIGA-Paper-Statements:thm:idw-l42b-1}{%
\isa{\isaconst{idw{\isacharunderscore}{\kern0pt}Do}\ \isavar{v}\ \isavar{a}\ \isavar{m}\ \isavar{{\isasymGamma}}\ {\isasymLongrightarrow}\ \isaconst{idw{\isacharunderscore}{\kern0pt}Do}\ \isavar{v}\ {\isacharparenleft}{\kern0pt}\isaconst{idw{\isacharunderscore}{\kern0pt}add}\ \isavar{c}\ \isavar{a}{\isacharparenright}{\kern0pt}\ \isavar{m}\ \isavar{{\isasymGamma}}}%
}%
\SNIP{SIGA-Paper-Statements:thm:idw-l42c-0}{%
\isakeywordONE{thm}\isamarkupfalse%
\ idw{\isacharunderscore}{\kern0pt}l{\isadigit{4}}{\isadigit{2}}c%
\isanewline%
}%
\SNIP{SIGA-Paper-Statements:thm:idw-l42c-1}{%
\isa{\isaconst{idw{\isacharunderscore}{\kern0pt}Do}\ \isavar{v}\ \isavar{a}\ \isavar{m}\ {\isacharparenleft}{\kern0pt}\isaconst{VNNat}\ \isaconst{TZ}\ {\isasymtriangleright}\ \isavar{{\isasymGamma}}{\isacharparenright}{\kern0pt}\ {\isasymLongrightarrow}\ \isaconst{idw{\isacharunderscore}{\kern0pt}Do}\ \isavar{v}\ \isavar{a}\ \isavar{m}\ \isavar{{\isasymGamma}}}%
}%
\SNIP{SIGA-Paper-Statements:thm:idw-inv-0}{%
\isakeywordONE{thm}\isamarkupfalse%
\ idw{\isacharunderscore}{\kern0pt}inv%
\isanewline%
}%
\SNIP{SIGA-Paper-Statements:thm:idw-inv-1}{%
\isa{{\isasymlbrakk}\isaconst{idw{\isacharunderscore}{\kern0pt}Do}\ \isavar{v}\ \isavar{a}\ \isavar{m}\ {\isacharparenleft}{\kern0pt}\isavar{C}\ {\isasymtriangleright}\ \isavar{{\isasymGamma}}{\isacharparenright}{\kern0pt}{\isacharsemicolon}{\kern0pt}\ \isaconst{idv{\isacharunderscore}{\kern0pt}cpd}\ \isavar{C}{\isacharsemicolon}{\kern0pt}\ {\isasymAnd}\isabound{S}{\isachardot}{\kern0pt}\ \isaconst{idv{\isacharunderscore}{\kern0pt}bas}\ \isabound{S}\ \isavar{C}\ {\isasymLongrightarrow}\ {\isasymexists}\isabound{B}{\isasymin}\isabound{S}{\isachardot}{\kern0pt}\ \isabound{B}\ {\isacharbar}{\kern0pt}{\isasymin}{\isacharbar}{\kern0pt}\ \isavar{X}{\isasymrbrakk}\ {\isasymLongrightarrow}\ \isaconst{idw{\isacharunderscore}{\kern0pt}Do}\ \isavar{v}\ \isavar{a}\ \isavar{m}\ {\isacharparenleft}{\kern0pt}\isavar{X}\ {\isacharbar}{\kern0pt}{\isasymunion}{\isacharbar}{\kern0pt}\ \isavar{{\isasymGamma}}{\isacharparenright}{\kern0pt}}%
}%
\SNIP{SIGA-Paper-Statements:thm:idw-l43-and1-0}{%
\isakeywordONE{thm}\isamarkupfalse%
\ idw{\isacharunderscore}{\kern0pt}l{\isadigit{4}}{\isadigit{3}}{\isacharunderscore}{\kern0pt}and{\isadigit{1}}%
\isanewline%
}%
\SNIP{SIGA-Paper-Statements:thm:idw-l43-and1-1}{%
\isa{\isaconst{idw{\isacharunderscore}{\kern0pt}Do}\ \isavar{v}\ \isavar{a}\ \isavar{m}\ {\isacharparenleft}{\kern0pt}\isaconst{VAnd}\ \isavar{A{\isadigit{0}}{\isachardot}{\kern0pt}{\isadigit{0}}}\ \isavar{A{\isadigit{1}}{\isachardot}{\kern0pt}{\isadigit{0}}}\ {\isasymtriangleright}\ \isavar{{\isasymGamma}}{\isacharparenright}{\kern0pt}\ {\isasymLongrightarrow}\ \isaconst{idw{\isacharunderscore}{\kern0pt}Do}\ \isavar{v}\ \isavar{a}\ \isavar{m}\ {\isacharparenleft}{\kern0pt}\isavar{A{\isadigit{0}}{\isachardot}{\kern0pt}{\isadigit{0}}}\ {\isasymtriangleright}\ \isavar{{\isasymGamma}}{\isacharparenright}{\kern0pt}}%
}%
\SNIP{SIGA-Paper-Statements:thm:idw-l43-and2-0}{%
\isakeywordONE{thm}\isamarkupfalse%
\ idw{\isacharunderscore}{\kern0pt}l{\isadigit{4}}{\isadigit{3}}{\isacharunderscore}{\kern0pt}and{\isadigit{2}}%
\isanewline%
}%
\SNIP{SIGA-Paper-Statements:thm:idw-l43-and2-1}{%
\isa{\isaconst{idw{\isacharunderscore}{\kern0pt}Do}\ \isavar{v}\ \isavar{a}\ \isavar{m}\ {\isacharparenleft}{\kern0pt}\isaconst{VAnd}\ \isavar{A{\isadigit{0}}{\isachardot}{\kern0pt}{\isadigit{0}}}\ \isavar{A{\isadigit{1}}{\isachardot}{\kern0pt}{\isadigit{0}}}\ {\isasymtriangleright}\ \isavar{{\isasymGamma}}{\isacharparenright}{\kern0pt}\ {\isasymLongrightarrow}\ \isaconst{idw{\isacharunderscore}{\kern0pt}Do}\ \isavar{v}\ \isavar{a}\ \isavar{m}\ {\isacharparenleft}{\kern0pt}\isavar{A{\isadigit{1}}{\isachardot}{\kern0pt}{\isadigit{0}}}\ {\isasymtriangleright}\ \isavar{{\isasymGamma}}{\isacharparenright}{\kern0pt}}%
}%
\SNIP{SIGA-Paper-Statements:thm:idw-l43-all-0}{%
\isakeywordONE{thm}\isamarkupfalse%
\ idw{\isacharunderscore}{\kern0pt}l{\isadigit{4}}{\isadigit{3}}{\isacharunderscore}{\kern0pt}all%
\isanewline%
}%
\SNIP{SIGA-Paper-Statements:thm:idw-l43-all-1}{%
\isa{\isaconst{idw{\isacharunderscore}{\kern0pt}Do}\ \isavar{v}\ \isavar{a}\ \isavar{m}\ {\isacharparenleft}{\kern0pt}\isaconst{VAll}\ \isavar{B}\ {\isasymtriangleright}\ \isavar{{\isasymGamma}}{\isacharparenright}{\kern0pt}\ {\isasymLongrightarrow}\ \isaconst{idw{\isacharunderscore}{\kern0pt}Do}\ \isavar{v}\ \isavar{a}\ \isavar{m}\ {\isacharparenleft}{\kern0pt}\isaconst{idv{\isacharunderscore}{\kern0pt}inst}\ {\isacharparenleft}{\kern0pt}\isaconst{id{\isadigit{1}}{\isacharunderscore}{\kern0pt}num}\ \isavar{n}{\isacharparenright}{\kern0pt}\ \isavar{B}\ {\isasymtriangleright}\ \isavar{{\isasymGamma}}{\isacharparenright}{\kern0pt}}%
}%
\SNIP{SIGA-Paper-Statements:thm:idw-inv-or-0}{%
\isakeywordONE{thm}\isamarkupfalse%
\ idw{\isacharunderscore}{\kern0pt}inv{\isacharunderscore}{\kern0pt}or%
\isanewline%
}%
\SNIP{SIGA-Paper-Statements:thm:idw-inv-or-1}{%
\isa{\isaconst{idw{\isacharunderscore}{\kern0pt}Do}\ \isavar{v}\ \isavar{a}\ \isavar{m}\ {\isacharparenleft}{\kern0pt}\isaconst{VOr}\ \isavar{A}\ \isavar{B}\ {\isasymtriangleright}\ \isavar{{\isasymGamma}}{\isacharparenright}{\kern0pt}\ {\isasymLongrightarrow}\ \isaconst{idw{\isacharunderscore}{\kern0pt}Do}\ \isavar{v}\ \isavar{a}\ \isavar{m}\ {\isacharparenleft}{\kern0pt}\isavar{A}\ {\isasymtriangleright}\ \isavar{B}\ {\isasymtriangleright}\ \isavar{{\isasymGamma}}{\isacharparenright}{\kern0pt}}%
}%
\SNIP{SIGA-Paper-Statements:thm:idw-l43-Pl-0}{%
\isakeywordONE{thm}\isamarkupfalse%
\ idw{\isacharunderscore}{\kern0pt}l{\isadigit{4}}{\isadigit{3}}{\isacharunderscore}{\kern0pt}Pl%
\isanewline%
}%
\SNIP{SIGA-Paper-Statements:thm:idw-l43-Pl-1}{%
\isa{{\isasymlbrakk}\isavar{j}\ {\isacharless}{\kern0pt}\ \isavar{u}{\isacharsemicolon}{\kern0pt}\ \isaconst{idw{\isacharunderscore}{\kern0pt}Do}\ \isavar{v}\ \isavar{a}\ \isavar{m}\ {\isacharparenleft}{\kern0pt}\isaconst{VPl}\ \isavar{B}\ {\isacharparenleft}{\kern0pt}\isaconst{id{\isadigit{1}}{\isacharunderscore}{\kern0pt}num}\ \isavar{u}{\isacharparenright}{\kern0pt}\ {\isacharparenleft}{\kern0pt}\isaconst{id{\isadigit{1}}{\isacharunderscore}{\kern0pt}num}\ \isavar{j}{\isacharparenright}{\kern0pt}\ {\isacharparenleft}{\kern0pt}\isaconst{id{\isadigit{1}}{\isacharunderscore}{\kern0pt}num}\ \isavar{n}{\isacharparenright}{\kern0pt}\ {\isasymtriangleright}\ \isavar{{\isasymGamma}}{\isacharparenright}{\kern0pt}{\isasymrbrakk}\ {\isasymLongrightarrow}\ \isaconst{idw{\isacharunderscore}{\kern0pt}Do}\ \isavar{v}\ \isavar{a}\ \isavar{m}\ {\isacharparenleft}{\kern0pt}\isaconst{VPA}\ \isavar{B}\ {\isacharparenleft}{\kern0pt}\isaconst{id{\isadigit{1}}{\isacharunderscore}{\kern0pt}num}\ \isavar{j}{\isacharparenright}{\kern0pt}\ {\isacharparenleft}{\kern0pt}\isaconst{id{\isadigit{1}}{\isacharunderscore}{\kern0pt}num}\ \isavar{n}{\isacharparenright}{\kern0pt}\ {\isasymtriangleright}\ \isavar{{\isasymGamma}}{\isacharparenright}{\kern0pt}}%
}%
\SNIP{SIGA-Paper-Statements:thm:idw-l43-NPl-0}{%
\isakeywordONE{thm}\isamarkupfalse%
\ idw{\isacharunderscore}{\kern0pt}l{\isadigit{4}}{\isadigit{3}}{\isacharunderscore}{\kern0pt}NPl%
\isanewline%
}%
\SNIP{SIGA-Paper-Statements:thm:idw-l43-NPl-1}{%
\isa{{\isasymlbrakk}\isavar{j}\ {\isacharless}{\kern0pt}\ \isavar{u}{\isacharsemicolon}{\kern0pt}\ \isaconst{idw{\isacharunderscore}{\kern0pt}Do}\ \isavar{v}\ \isavar{a}\ \isavar{m}\ {\isacharparenleft}{\kern0pt}\isaconst{VNPl}\ \isavar{B}\ {\isacharparenleft}{\kern0pt}\isaconst{id{\isadigit{1}}{\isacharunderscore}{\kern0pt}num}\ \isavar{u}{\isacharparenright}{\kern0pt}\ {\isacharparenleft}{\kern0pt}\isaconst{id{\isadigit{1}}{\isacharunderscore}{\kern0pt}num}\ \isavar{j}{\isacharparenright}{\kern0pt}\ {\isacharparenleft}{\kern0pt}\isaconst{id{\isadigit{1}}{\isacharunderscore}{\kern0pt}num}\ \isavar{n}{\isacharparenright}{\kern0pt}\ {\isasymtriangleright}\ \isavar{{\isasymGamma}}{\isacharparenright}{\kern0pt}{\isasymrbrakk}\ {\isasymLongrightarrow}\ \isaconst{idw{\isacharunderscore}{\kern0pt}Do}\ \isavar{v}\ \isavar{a}\ \isavar{m}\ {\isacharparenleft}{\kern0pt}\isaconst{VNPA}\ \isavar{B}\ {\isacharparenleft}{\kern0pt}\isaconst{id{\isadigit{1}}{\isacharunderscore}{\kern0pt}num}\ \isavar{j}{\isacharparenright}{\kern0pt}\ {\isacharparenleft}{\kern0pt}\isaconst{id{\isadigit{1}}{\isacharunderscore}{\kern0pt}num}\ \isavar{n}{\isacharparenright}{\kern0pt}\ {\isasymtriangleright}\ \isavar{{\isasymGamma}}{\isacharparenright}{\kern0pt}}%
}%
\SNIP{SIGA-Paper-Statements:thm:idw-l44-0}{%
\isakeywordONE{thm}\isamarkupfalse%
\ idw{\isacharunderscore}{\kern0pt}l{\isadigit{4}}{\isadigit{4}}%
\isanewline%
}%
\SNIP{SIGA-Paper-Statements:thm:idw-l44-1}{%
\isa{{\isasymlbrakk}\isaconst{idv{\isacharunderscore}{\kern0pt}red}\ \isavar{C}{\isacharsemicolon}{\kern0pt}\ \isaconst{idv{\isacharunderscore}{\kern0pt}cl}\ {\isadigit{0}}\ \isavar{C}{\isacharsemicolon}{\kern0pt}\ \isaconst{idv{\isacharunderscore}{\kern0pt}len}\ \isavar{C}\ {\isasymle}\ \isavar{m}{\isacharsemicolon}{\kern0pt}\ \isaconst{idw{\isacharunderscore}{\kern0pt}Do}\ \isavar{v}\ \isavar{a}\ \isavar{m}\ {\isacharparenleft}{\kern0pt}\isaconst{idv{\isacharunderscore}{\kern0pt}neg}\ \isavar{C}\ {\isasymtriangleright}\ \isavar{{\isasymGamma}{\isadigit{0}}{\isachardot}{\kern0pt}{\isadigit{0}}}{\isacharparenright}{\kern0pt}{\isacharsemicolon}{\kern0pt}\ \isaconst{idw{\isacharunderscore}{\kern0pt}Do}\ \isavar{v}\ \isavar{b}\ \isavar{m}\ {\isacharparenleft}{\kern0pt}\isavar{C}\ {\isasymtriangleright}\ \isavar{{\isasymGamma}}{\isacharparenright}{\kern0pt}{\isasymrbrakk}\ {\isasymLongrightarrow}\ \isaconst{idw{\isacharunderscore}{\kern0pt}Do}\ \isavar{v}\ {\isacharparenleft}{\kern0pt}\isaconst{idw{\isacharunderscore}{\kern0pt}add}\ \isavar{a}\ \isavar{b}{\isacharparenright}{\kern0pt}\ \isavar{m}\ {\isacharparenleft}{\kern0pt}\isavar{{\isasymGamma}{\isadigit{0}}{\isachardot}{\kern0pt}{\isadigit{0}}}\ {\isacharbar}{\kern0pt}{\isasymunion}{\isacharbar}{\kern0pt}\ \isavar{{\isasymGamma}}{\isacharparenright}{\kern0pt}}%
}%
\SNIP{SIGA-Paper-Statements:thm:idw-l45-0}{%
\isakeywordONE{thm}\isamarkupfalse%
\ idw{\isacharunderscore}{\kern0pt}l{\isadigit{4}}{\isadigit{5}}%
\isanewline%
}%
\SNIP{SIGA-Paper-Statements:thm:idw-l45-1}{%
\isa{{\isasymlbrakk}\isaconst{idw{\isacharunderscore}{\kern0pt}Do}\ \isavar{v}\ \isavar{a}\ {\isacharparenleft}{\kern0pt}\isaconst{Suc}\ \isavar{m}{\isacharparenright}{\kern0pt}\ \isavar{{\isasymGamma}}{\isacharsemicolon}{\kern0pt}\ \isaconst{idw{\isacharunderscore}{\kern0pt}T}\ \isavar{{\isasymrho}}\ \isavar{a}{\isacharsemicolon}{\kern0pt}\ {\isadigit{0}}\ {\isacharless}{\kern0pt}\ \isavar{m}{\isasymrbrakk}\ {\isasymLongrightarrow}\ \isaconst{idw{\isacharunderscore}{\kern0pt}Do}\ \isavar{v}\ {\isacharparenleft}{\kern0pt}\isaconst{WP}\ \isavar{{\isasymrho}}\ \isavar{a}\ \isaconst{WZ}{\isacharparenright}{\kern0pt}\ \isavar{m}\ \isavar{{\isasymGamma}}}%
}%
\SNIP{SIGA-Paper-Statements:thm:idw-l46-0}{%
\isakeywordONE{thm}\isamarkupfalse%
\ idw{\isacharunderscore}{\kern0pt}l{\isadigit{4}}{\isadigit{6}}%
\isanewline%
}%
\SNIP{SIGA-Paper-Statements:thm:idw-l46-1}{%
\isa{{\isasymlbrakk}\isaconst{idw{\isacharunderscore}{\kern0pt}Do}\ \isavar{{\isasymnu}}\ \isavar{a}\ {\isadigit{1}}\ \isavar{{\isasymGamma}}{\isacharsemicolon}{\kern0pt}\ {\isasymforall}\isabound{B}{\isacharbar}{\kern0pt}{\isasymin}{\isacharbar}{\kern0pt}\isavar{{\isasymGamma}}{\isachardot}{\kern0pt}\ \isaconst{idv{\isacharunderscore}{\kern0pt}cl}\ {\isadigit{0}}\ \isabound{B}\ {\isasymand}\ \isaconst{idv{\isacharunderscore}{\kern0pt}pos}\ \isavar{v}\ \isabound{B}{\isasymrbrakk}\ {\isasymLongrightarrow}\ \isaconst{idw{\isacharunderscore}{\kern0pt}Do}\ \isavar{{\isasymnu}}\ {\isacharparenleft}{\kern0pt}\isaconst{WP}\ {\isacharparenleft}{\kern0pt}\isaconst{Some}\ \isavar{v}{\isacharparenright}{\kern0pt}\ \isavar{a}\ \isaconst{WZ}{\isacharparenright}{\kern0pt}\ {\isadigit{1}}\ \isavar{{\isasymGamma}}}%
}%
\SNIP{SIGA-Paper-Statements:thm:idw-l47-0}{%
\isakeywordONE{thm}\isamarkupfalse%
\ idw{\isacharunderscore}{\kern0pt}l{\isadigit{4}}{\isadigit{7}}%
\isanewline%
}%
\SNIP{SIGA-Paper-Statements:thm:idw-l47-1}{%
\isa{{\isasymlbrakk}\isaconst{idw{\isacharunderscore}{\kern0pt}Do}\ \isavar{{\isasymnu}}\ \isavar{a}\ {\isadigit{1}}\ {\isacharparenleft}{\kern0pt}\isaconst{fset{\isacharunderscore}{\kern0pt}of{\isacharunderscore}{\kern0pt}list}\ {\isacharparenleft}{\kern0pt}\isaconst{map}\ {\isacharparenleft}{\kern0pt}{\isasymlambda}\isabound{i}{\isachardot}{\kern0pt}\ \isaconst{VNNat}\ {\isacharparenleft}{\kern0pt}\isaconst{id{\isadigit{1}}{\isacharunderscore}{\kern0pt}num}\ \isabound{i}{\isacharparenright}{\kern0pt}{\isacharparenright}{\kern0pt}\ \isavar{is}{\isacharparenright}{\kern0pt}\ {\isacharbar}{\kern0pt}{\isasymunion}{\isacharbar}{\kern0pt}\ \isavar{{\isasymGamma}}{\isacharparenright}{\kern0pt}{\isacharsemicolon}{\kern0pt}\ {\isasymforall}\isabound{A}{\isacharbar}{\kern0pt}{\isasymin}{\isacharbar}{\kern0pt}\isavar{{\isasymGamma}}{\isachardot}{\kern0pt}\ \isaconst{idv{\isacharunderscore}{\kern0pt}LNp}\ \isabound{A}\ {\isasymand}\ \isaconst{idv{\isacharunderscore}{\kern0pt}cl}\ {\isadigit{0}}\ \isabound{A}{\isacharsemicolon}{\kern0pt}\ {\isadigit{2}}\ {\isasymle}\ \isavar{n}{\isacharsemicolon}{\kern0pt}\ {\isasymforall}\isabound{i}{\isasymin}\isaconst{set}\ \isavar{is}{\isachardot}{\kern0pt}\ {\isadigit{3}}\ {\isacharasterisk}{\kern0pt}\ \isabound{i}\ {\isasymle}\ \isavar{n}{\isasymrbrakk}\ {\isasymLongrightarrow}\ \isaconst{idv{\isacharunderscore}{\kern0pt}modk}\ \isavar{{\isasymGamma}}\ {\isacharparenleft}{\kern0pt}\isaconst{b{\isadigit{8}}{\isadigit{7}}cw{\isacharunderscore}{\kern0pt}H}\ {\isacharparenleft}{\kern0pt}\isaconst{WP}\ {\isacharparenleft}{\kern0pt}\isaconst{Some}\ {\isadigit{0}}{\isacharparenright}{\kern0pt}\ \isavar{a}\ \isaconst{WZ}{\isacharparenright}{\kern0pt}\ \isavar{n}{\isacharparenright}{\kern0pt}}%
}%
\SNIP{SIGA-Paper-Statements:thm:idw-l47-gen-0}{%
\isakeywordONE{thm}\isamarkupfalse%
\ idw{\isacharunderscore}{\kern0pt}l{\isadigit{4}}{\isadigit{7}}{\isacharunderscore}{\kern0pt}gen%
\isanewline%
}%
\SNIP{SIGA-Paper-Statements:thm:idw-l47-gen-1}{%
\isa{{\isasymlbrakk}\isaconst{idw{\isacharunderscore}{\kern0pt}Dp}\ \isaconst{idw{\isacharunderscore}{\kern0pt}Dlo}\ {\isacharparenleft}{\kern0pt}{\isasymlambda}\isabound{w}{\isachardot}{\kern0pt}\ \isaconst{otw{\isacharunderscore}{\kern0pt}lvlt}\ {\isacharparenleft}{\kern0pt}\isaconst{Some}\ \isabound{w}{\isacharparenright}{\kern0pt}\ \isavar{{\isasymnu}}{\isacharparenright}{\kern0pt}\ \isavar{a}\ \isavar{m}\ \isavar{{\isasymTheta}}{\isacharsemicolon}{\kern0pt}\ \isavar{m}\ {\isacharequal}{\kern0pt}\ {\isadigit{1}}{\isacharsemicolon}{\kern0pt}\ \isavar{{\isasymTheta}}\ {\isacharequal}{\kern0pt}\ \isavar{I}\ {\isacharbar}{\kern0pt}{\isasymunion}{\isacharbar}{\kern0pt}\ \isavar{{\isasymGamma}}{\isacharsemicolon}{\kern0pt}\ \isaconst{idv{\isacharunderscore}{\kern0pt}negs}\ \isavar{I}\ \isavar{n}{\isacharsemicolon}{\kern0pt}\ \isaconst{idv{\isacharunderscore}{\kern0pt}Lp}\ \isavar{{\isasymGamma}}{\isacharsemicolon}{\kern0pt}\ {\isadigit{2}}\ {\isasymle}\ \isavar{n}{\isasymrbrakk}\ {\isasymLongrightarrow}\ \isaconst{idv{\isacharunderscore}{\kern0pt}modk}\ \isavar{{\isasymGamma}}\ {\isacharparenleft}{\kern0pt}\isaconst{b{\isadigit{8}}{\isadigit{7}}cw{\isacharunderscore}{\kern0pt}H}\ {\isacharparenleft}{\kern0pt}\isaconst{WP}\ {\isacharparenleft}{\kern0pt}\isaconst{Some}\ {\isadigit{0}}{\isacharparenright}{\kern0pt}\ \isavar{a}\ \isaconst{WZ}{\isacharparenright}{\kern0pt}\ \isavar{n}{\isacharparenright}{\kern0pt}}%
}%
\SNIP{SIGA-Paper-Statements:thm:idw-l48-omega-0}{%
\isakeywordONE{thm}\isamarkupfalse%
\ idw{\isacharunderscore}{\kern0pt}l{\isadigit{4}}{\isadigit{8}}{\isacharunderscore}{\kern0pt}omega%
\isanewline%
}%
\SNIP{SIGA-Paper-Statements:thm:idw-l48-omega-1}{%
\isa{{\isasymlbrakk}\isaconst{idw{\isacharunderscore}{\kern0pt}Dw}\ {\isacharparenleft}{\kern0pt}\isaconst{b{\isadigit{8}}{\isadigit{7}}cw{\isacharunderscore}{\kern0pt}D}\ \isavar{m}\ \isaconst{WZ}{\isacharparenright}{\kern0pt}\ {\isadigit{1}}\ {\isacharbraceleft}{\kern0pt}{\isacharbar}{\kern0pt}\isaconst{idv{\isacharunderscore}{\kern0pt}rN}\ {\isacharparenleft}{\kern0pt}\isaconst{VAll}\ {\isacharparenleft}{\kern0pt}\isaconst{VEx}\ \isavar{{\isasymphi}}{\isacharparenright}{\kern0pt}{\isacharparenright}{\kern0pt}{\isacharbar}{\kern0pt}{\isacharbraceright}{\kern0pt}{\isacharsemicolon}{\kern0pt}\ \isavar{m}\ {\isasymnoteq}\ {\isadigit{0}}{\isacharsemicolon}{\kern0pt}\ \isaconst{idv{\isacharunderscore}{\kern0pt}sig{\isadigit{1}}}\ \isavar{{\isasymphi}}{\isacharsemicolon}{\kern0pt}\ \isaconst{idv{\isacharunderscore}{\kern0pt}cl}\ {\isadigit{2}}\ \isavar{{\isasymphi}}{\isasymrbrakk}\ {\isasymLongrightarrow}\ {\isasymexists}\isabound{p}{\isachardot}{\kern0pt}\ {\isasymforall}\isabound{n}{\isasymge}\isabound{p}{\isachardot}{\kern0pt}\ {\isasymexists}\isabound{k}{\isacharless}{\kern0pt}\isaconst{b{\isadigit{8}}{\isadigit{7}}cw{\isacharunderscore}{\kern0pt}H}\ {\isacharparenleft}{\kern0pt}\isaconst{b{\isadigit{8}}{\isadigit{7}}cw{\isacharunderscore}{\kern0pt}c}\ \isabound{n}{\isacharparenright}{\kern0pt}\ {\isadigit{1}}{\isachardot}{\kern0pt}\ \isaconst{idv{\isacharunderscore}{\kern0pt}true}\ {\isacharparenleft}{\kern0pt}\isaconst{idv{\isacharunderscore}{\kern0pt}inst}\ {\isacharparenleft}{\kern0pt}\isaconst{id{\isadigit{1}}{\isacharunderscore}{\kern0pt}num}\ \isabound{n}{\isacharparenright}{\kern0pt}\ {\isacharparenleft}{\kern0pt}\isaconst{idv{\isacharunderscore}{\kern0pt}inst}\ {\isacharparenleft}{\kern0pt}\isaconst{id{\isadigit{1}}{\isacharunderscore}{\kern0pt}num}\ \isabound{k}{\isacharparenright}{\kern0pt}\ \isavar{{\isasymphi}}{\isacharparenright}{\kern0pt}{\isacharparenright}{\kern0pt}}%
}%
\SNIP{SIGA-Paper-Statements:thm:idw-F4-bound-0}{%
\isakeywordONE{thm}\isamarkupfalse%
\ idw{\isacharunderscore}{\kern0pt}F{\isadigit{4}}{\isacharunderscore}{\kern0pt}bound%
\isanewline%
}%
\SNIP{SIGA-Paper-Statements:thm:idw-F4-bound-1}{%
\isa{\isaconst{b{\isadigit{8}}{\isadigit{7}}cw{\isacharunderscore}{\kern0pt}H}\ {\isacharparenleft}{\kern0pt}\isaconst{idw{\isacharunderscore}{\kern0pt}c}\ {\isacharparenleft}{\kern0pt}\isaconst{Some}\ \isavar{v}{\isacharparenright}{\kern0pt}\ \isavar{n}{\isacharparenright}{\kern0pt}\ {\isadigit{1}}\ {\isacharequal}{\kern0pt}\ \isaconst{b{\isadigit{8}}{\isadigit{7}}c{\isacharunderscore}{\kern0pt}H}\ {\isacharparenleft}{\kern0pt}\isaconst{b{\isadigit{8}}{\isadigit{7}}c{\isacharunderscore}{\kern0pt}c}\ \isavar{v}\ \isavar{n}{\isacharparenright}{\kern0pt}\ {\isadigit{1}}}%
}%
\SNIP{SIGA-Paper-Statements:thm:idw-l49a-0}{%
\isakeywordONE{thm}\isamarkupfalse%
\ idw{\isacharunderscore}{\kern0pt}l{\isadigit{4}}{\isadigit{9}}a%
\isanewline%
}%
\SNIP{SIGA-Paper-Statements:thm:idw-l49a-1}{%
\isa{\isaconst{idw{\isacharunderscore}{\kern0pt}ll}\ {\isadigit{1}}\ {\isacharparenleft}{\kern0pt}\isaconst{idw{\isacharunderscore}{\kern0pt}kbv}\ \isavar{{\isasymnu}}\ \isavar{k}{\isacharparenright}{\kern0pt}\ {\isacharparenleft}{\kern0pt}\isaconst{idw{\isacharunderscore}{\kern0pt}kbv}\ \isavar{{\isasymnu}}\ {\isacharparenleft}{\kern0pt}\isaconst{Suc}\ \isavar{k}{\isacharparenright}{\kern0pt}{\isacharparenright}{\kern0pt}}%
}%
\SNIP{SIGA-Paper-Statements:thm:idw-l49b-0}{%
\isakeywordONE{thm}\isamarkupfalse%
\ idw{\isacharunderscore}{\kern0pt}l{\isadigit{4}}{\isadigit{9}}b%
\isanewline%
}%
\SNIP{SIGA-Paper-Statements:thm:idw-l49b-1}{%
\isa{\isaconst{idw{\isacharunderscore}{\kern0pt}arr}\ {\isadigit{6}}\ {\isacharparenleft}{\kern0pt}\isaconst{idw{\isacharunderscore}{\kern0pt}kbv}\ \isavar{{\isasymnu}}\ \isavar{k}{\isacharparenright}{\kern0pt}\ {\isacharparenleft}{\kern0pt}\isaconst{idw{\isacharunderscore}{\kern0pt}kbv}\ \isavar{{\isasymnu}}\ {\isacharparenleft}{\kern0pt}\isaconst{Suc}\ \isavar{k}{\isacharparenright}{\kern0pt}{\isacharparenright}{\kern0pt}}%
}%
\SNIP{SIGA-Paper-Statements:thm:idw-l410-0}{%
\isakeywordONE{thm}\isamarkupfalse%
\ idw{\isacharunderscore}{\kern0pt}l{\isadigit{4}}{\isadigit{1}}{\isadigit{0}}%
\isanewline%
}%
\SNIP{SIGA-Paper-Statements:thm:idw-l410-1}{%
\isa{\isaconst{idv{\isacharunderscore}{\kern0pt}cl}\ {\isadigit{0}}\ \isavar{A}\ {\isasymLongrightarrow}\ \isaconst{idw{\isacharunderscore}{\kern0pt}Do}\ \isavar{{\isasymnu}}\ {\isacharparenleft}{\kern0pt}\isaconst{idw{\isacharunderscore}{\kern0pt}kbv}\ \isavar{{\isasymnu}}\ {\isacharparenleft}{\kern0pt}\isaconst{idv{\isacharunderscore}{\kern0pt}len}\ \isavar{A}{\isacharparenright}{\kern0pt}{\isacharparenright}{\kern0pt}\ {\isadigit{0}}\ {\isacharbraceleft}{\kern0pt}{\isacharbar}{\kern0pt}\isaconst{idv{\isacharunderscore}{\kern0pt}neg}\ \isavar{A}{\isacharcomma}{\kern0pt}\ \isavar{A}{\isacharbar}{\kern0pt}{\isacharbraceright}{\kern0pt}}%
}%
\SNIP{SIGA-Paper-Statements:thm:idw-l410-G-0}{%
\isakeywordONE{thm}\isamarkupfalse%
\ idw{\isacharunderscore}{\kern0pt}l{\isadigit{4}}{\isadigit{1}}{\isadigit{0}}{\isacharunderscore}{\kern0pt}G%
\isanewline%
}%
\SNIP{SIGA-Paper-Statements:thm:idw-l410-G-1}{%
\isa{\isaconst{idv{\isacharunderscore}{\kern0pt}cl}\ {\isadigit{0}}\ \isavar{A}\ {\isasymLongrightarrow}\ \isaconst{idw{\isacharunderscore}{\kern0pt}Do}\ \isavar{{\isasymnu}}\ {\isacharparenleft}{\kern0pt}\isaconst{idw{\isacharunderscore}{\kern0pt}kbv}\ \isavar{{\isasymnu}}\ {\isacharparenleft}{\kern0pt}\isaconst{idv{\isacharunderscore}{\kern0pt}len}\ \isavar{A}{\isacharparenright}{\kern0pt}{\isacharparenright}{\kern0pt}\ \isavar{m}\ {\isacharparenleft}{\kern0pt}\isaconst{idv{\isacharunderscore}{\kern0pt}neg}\ \isavar{A}\ {\isasymtriangleright}\ \isavar{A}\ {\isasymtriangleright}\ \isavar{{\isasymGamma}}{\isacharparenright}{\kern0pt}}%
}%
\SNIP{SIGA-Paper-Statements:thm:idw-l411-0}{%
\isakeywordONE{thm}\isamarkupfalse%
\ idw{\isacharunderscore}{\kern0pt}l{\isadigit{4}}{\isadigit{1}}{\isadigit{1}}%
\isanewline%
}%
\SNIP{SIGA-Paper-Statements:thm:idw-l411-1}{%
\isa{\isaconst{idv{\isacharunderscore}{\kern0pt}cl}\ {\isadigit{1}}\ \isavar{F}\ {\isasymLongrightarrow}\ \isaconst{idw{\isacharunderscore}{\kern0pt}Do}\ \isavar{{\isasymnu}}\ {\isacharparenleft}{\kern0pt}\isaconst{idw{\isacharunderscore}{\kern0pt}add}\ {\isacharparenleft}{\kern0pt}\isaconst{idw{\isacharunderscore}{\kern0pt}kbv}\ \isavar{{\isasymnu}}\ {\isacharparenleft}{\kern0pt}\isaconst{idv{\isacharunderscore}{\kern0pt}len}\ \isavar{F}{\isacharparenright}{\kern0pt}{\isacharparenright}{\kern0pt}\ {\isacharparenleft}{\kern0pt}\isaconst{WP}\ {\isacharparenleft}{\kern0pt}\isaconst{Some}\ {\isadigit{0}}{\isacharparenright}{\kern0pt}\ \isaconst{idw{\isacharunderscore}{\kern0pt}one}\ \isaconst{WZ}{\isacharparenright}{\kern0pt}{\isacharparenright}{\kern0pt}\ {\isadigit{0}}\ {\isacharbraceleft}{\kern0pt}{\isacharbar}{\kern0pt}\isaconst{idv{\isacharunderscore}{\kern0pt}neg}\ {\isacharparenleft}{\kern0pt}\isaconst{idv{\isacharunderscore}{\kern0pt}inst}\ \isaconst{TZ}\ \isavar{F}{\isacharparenright}{\kern0pt}{\isacharcomma}{\kern0pt}\ \isaconst{idv{\isacharunderscore}{\kern0pt}neg}\ {\isacharparenleft}{\kern0pt}\isaconst{idv{\isacharunderscore}{\kern0pt}Gs}\ \isavar{F}{\isacharparenright}{\kern0pt}{\isacharcomma}{\kern0pt}\ \isaconst{VNNat}\ {\isacharparenleft}{\kern0pt}\isaconst{id{\isadigit{1}}{\isacharunderscore}{\kern0pt}num}\ \isavar{n}{\isacharparenright}{\kern0pt}{\isacharcomma}{\kern0pt}\ \isaconst{idv{\isacharunderscore}{\kern0pt}inst}\ {\isacharparenleft}{\kern0pt}\isaconst{id{\isadigit{1}}{\isacharunderscore}{\kern0pt}num}\ \isavar{n}{\isacharparenright}{\kern0pt}\ \isavar{F}{\isacharbar}{\kern0pt}{\isacharbraceright}{\kern0pt}}%
}%
\SNIP{SIGA-Paper-Statements:thm:idw-l412-gen-0}{%
\isakeywordONE{thm}\isamarkupfalse%
\ idw{\isacharunderscore}{\kern0pt}l{\isadigit{4}}{\isadigit{1}}{\isadigit{2}}{\isacharunderscore}{\kern0pt}gen%
\isanewline%
}%
\SNIP{SIGA-Paper-Statements:thm:idw-l412-gen-1}{%
\isa{{\isasymlbrakk}\isaconst{idw{\isacharunderscore}{\kern0pt}Dp}\ \isaconst{idw{\isacharunderscore}{\kern0pt}Dlo}\ {\isacharparenleft}{\kern0pt}{\isasymlambda}\isabound{w}{\isachardot}{\kern0pt}\ \isaconst{otw{\isacharunderscore}{\kern0pt}lvlt}\ {\isacharparenleft}{\kern0pt}\isaconst{Some}\ \isabound{w}{\isacharparenright}{\kern0pt}\ {\isacharparenleft}{\kern0pt}\isaconst{Some}\ \isavar{u}{\isacharparenright}{\kern0pt}{\isacharparenright}{\kern0pt}\ \isavar{a}\ \isavar{m}\ \isavar{{\isasymTheta}}{\isacharsemicolon}{\kern0pt}\ \isavar{m}\ {\isacharequal}{\kern0pt}\ {\isadigit{1}}{\isacharsemicolon}{\kern0pt}\ \isavar{{\isasymTheta}}\ {\isacharequal}{\kern0pt}\ \isavar{{\isasymGamma}{\isadigit{0}}{\isachardot}{\kern0pt}{\isadigit{0}}}\ {\isacharbar}{\kern0pt}{\isasymunion}{\isacharbar}{\kern0pt}\ \isavar{{\isasymGamma}}{\isacharsemicolon}{\kern0pt}\ {\isasymforall}\isabound{B}{\isacharbar}{\kern0pt}{\isasymin}{\isacharbar}{\kern0pt}\isavar{{\isasymTheta}}{\isachardot}{\kern0pt}\ \isaconst{idv{\isacharunderscore}{\kern0pt}pos}\ \isavar{u}\ \isabound{B}{\isacharsemicolon}{\kern0pt}\ \isaconst{idv{\isacharunderscore}{\kern0pt}cl}\ {\isadigit{1}}\ \isavar{F}{\isacharsemicolon}{\kern0pt}\ \isaconst{otw{\isacharunderscore}{\kern0pt}lvle}\ {\isacharparenleft}{\kern0pt}\isaconst{Some}\ \isavar{u}{\isacharparenright}{\kern0pt}\ \isavar{{\isasymnu}}{\isasymrbrakk}\ {\isasymLongrightarrow}\ \isaconst{idw{\isacharunderscore}{\kern0pt}Do}\ \isavar{{\isasymnu}}\ {\isacharparenleft}{\kern0pt}\isaconst{idw{\isacharunderscore}{\kern0pt}add}\ {\isacharparenleft}{\kern0pt}\isaconst{idw{\isacharunderscore}{\kern0pt}kbv}\ \isavar{{\isasymnu}}\ {\isacharparenleft}{\kern0pt}\isaconst{idv{\isacharunderscore}{\kern0pt}len}\ \isavar{F}{\isacharparenright}{\kern0pt}{\isacharparenright}{\kern0pt}\ \isavar{a}{\isacharparenright}{\kern0pt}\ {\isadigit{1}}\ {\isacharparenleft}{\kern0pt}\isavar{{\isasymGamma}{\isadigit{0}}{\isachardot}{\kern0pt}{\isadigit{0}}}\ {\isacharbar}{\kern0pt}{\isasymunion}{\isacharbar}{\kern0pt}\ {\isacharparenleft}{\kern0pt}\isaconst{idv{\isacharunderscore}{\kern0pt}neg}\ {\isacharparenleft}{\kern0pt}\isaconst{idv{\isacharunderscore}{\kern0pt}G}\ \isavar{Aop}\ \isavar{u}\ \isavar{F}{\isacharparenright}{\kern0pt}\ {\isasymtriangleright}\ \isaconst{idv{\isacharunderscore}{\kern0pt}star}\ \isavar{Aop}\ \isavar{u}\ \isavar{F}\ {\isacharbar}{\kern0pt}{\isacharbackquote}{\kern0pt}{\isacharbar}{\kern0pt}\ \isavar{{\isasymGamma}}{\isacharparenright}{\kern0pt}{\isacharparenright}{\kern0pt}}%
}%
\SNIP{SIGA-Paper-Statements:thm:idw-l412-prop-0}{%
\isakeywordONE{thm}\isamarkupfalse%
\ idw{\isacharunderscore}{\kern0pt}l{\isadigit{4}}{\isadigit{1}}{\isadigit{2}}{\isacharunderscore}{\kern0pt}prop%
\isanewline%
}%
\SNIP{SIGA-Paper-Statements:thm:idw-l412-prop-1}{%
\isa{{\isasymlbrakk}\isaconst{idw{\isacharunderscore}{\kern0pt}Dlo}\ \isavar{u}\ \isavar{a}\ {\isadigit{1}}\ {\isacharparenleft}{\kern0pt}\isavar{{\isasymGamma}{\isadigit{0}}{\isachardot}{\kern0pt}{\isadigit{0}}}\ {\isacharbar}{\kern0pt}{\isasymunion}{\isacharbar}{\kern0pt}\ \isavar{{\isasymGamma}}{\isacharparenright}{\kern0pt}{\isacharsemicolon}{\kern0pt}\ {\isasymforall}\isabound{B}{\isacharbar}{\kern0pt}{\isasymin}{\isacharbar}{\kern0pt}\isavar{{\isasymGamma}{\isadigit{0}}{\isachardot}{\kern0pt}{\isadigit{0}}}\ {\isacharbar}{\kern0pt}{\isasymunion}{\isacharbar}{\kern0pt}\ \isavar{{\isasymGamma}}{\isachardot}{\kern0pt}\ \isaconst{idv{\isacharunderscore}{\kern0pt}pos}\ \isavar{u}\ \isabound{B}{\isacharsemicolon}{\kern0pt}\ \isaconst{idv{\isacharunderscore}{\kern0pt}cl}\ {\isadigit{1}}\ \isavar{F}{\isacharsemicolon}{\kern0pt}\ \isaconst{otw{\isacharunderscore}{\kern0pt}lvle}\ {\isacharparenleft}{\kern0pt}\isaconst{Some}\ \isavar{u}{\isacharparenright}{\kern0pt}\ \isavar{{\isasymnu}}{\isasymrbrakk}\ {\isasymLongrightarrow}\ \isaconst{idw{\isacharunderscore}{\kern0pt}Do}\ \isavar{{\isasymnu}}\ {\isacharparenleft}{\kern0pt}\isaconst{idw{\isacharunderscore}{\kern0pt}add}\ {\isacharparenleft}{\kern0pt}\isaconst{idw{\isacharunderscore}{\kern0pt}kbv}\ \isavar{{\isasymnu}}\ {\isacharparenleft}{\kern0pt}\isaconst{idv{\isacharunderscore}{\kern0pt}len}\ \isavar{F}{\isacharparenright}{\kern0pt}{\isacharparenright}{\kern0pt}\ \isavar{a}{\isacharparenright}{\kern0pt}\ {\isadigit{1}}\ {\isacharparenleft}{\kern0pt}\isavar{{\isasymGamma}{\isadigit{0}}{\isachardot}{\kern0pt}{\isadigit{0}}}\ {\isacharbar}{\kern0pt}{\isasymunion}{\isacharbar}{\kern0pt}\ {\isacharparenleft}{\kern0pt}\isaconst{idv{\isacharunderscore}{\kern0pt}neg}\ {\isacharparenleft}{\kern0pt}\isaconst{idv{\isacharunderscore}{\kern0pt}G}\ \isavar{A}\ \isavar{u}\ \isavar{F}{\isacharparenright}{\kern0pt}\ {\isasymtriangleright}\ \isaconst{idv{\isacharunderscore}{\kern0pt}star}\ \isavar{A}\ \isavar{u}\ \isavar{F}\ {\isacharbar}{\kern0pt}{\isacharbackquote}{\kern0pt}{\isacharbar}{\kern0pt}\ \isavar{{\isasymGamma}}{\isacharparenright}{\kern0pt}{\isacharparenright}{\kern0pt}}%
}%
\SNIP{SIGA-Paper-Statements:thm:idw-l412-0}{%
\isakeywordONE{thm}\isamarkupfalse%
\ idw{\isacharunderscore}{\kern0pt}l{\isadigit{4}}{\isadigit{1}}{\isadigit{2}}%
\isanewline%
}%
\SNIP{SIGA-Paper-Statements:thm:idw-l412-1}{%
\isa{{\isasymlbrakk}\isaconst{idw{\isacharunderscore}{\kern0pt}Dlo}\ \isavar{u}\ \isavar{a}\ {\isadigit{1}}\ {\isacharparenleft}{\kern0pt}\isaconst{VPA}\ \isavar{A}\ {\isacharparenleft}{\kern0pt}\isaconst{id{\isadigit{1}}{\isacharunderscore}{\kern0pt}num}\ \isavar{u}{\isacharparenright}{\kern0pt}\ {\isacharparenleft}{\kern0pt}\isaconst{id{\isadigit{1}}{\isacharunderscore}{\kern0pt}num}\ \isavar{n}{\isacharparenright}{\kern0pt}\ {\isasymtriangleright}\ \isavar{{\isasymDelta}}{\isacharparenright}{\kern0pt}{\isacharsemicolon}{\kern0pt}\ {\isasymforall}\isabound{B}{\isacharbar}{\kern0pt}{\isasymin}{\isacharbar}{\kern0pt}\isavar{{\isasymDelta}}{\isachardot}{\kern0pt}\ \isaconst{idv{\isacharunderscore}{\kern0pt}pos}\ \isavar{u}\ \isabound{B}{\isacharsemicolon}{\kern0pt}\ \isaconst{idv{\isacharunderscore}{\kern0pt}cl}\ {\isadigit{1}}\ \isavar{F}{\isacharsemicolon}{\kern0pt}\ \isaconst{otw{\isacharunderscore}{\kern0pt}lvle}\ {\isacharparenleft}{\kern0pt}\isaconst{Some}\ \isavar{u}{\isacharparenright}{\kern0pt}\ \isavar{{\isasymnu}}{\isasymrbrakk}\ {\isasymLongrightarrow}\ \isaconst{idw{\isacharunderscore}{\kern0pt}Do}\ \isavar{{\isasymnu}}\ {\isacharparenleft}{\kern0pt}\isaconst{idw{\isacharunderscore}{\kern0pt}add}\ {\isacharparenleft}{\kern0pt}\isaconst{idw{\isacharunderscore}{\kern0pt}kbv}\ \isavar{{\isasymnu}}\ {\isacharparenleft}{\kern0pt}\isaconst{idv{\isacharunderscore}{\kern0pt}len}\ \isavar{F}{\isacharparenright}{\kern0pt}{\isacharparenright}{\kern0pt}\ \isavar{a}{\isacharparenright}{\kern0pt}\ {\isadigit{1}}\ {\isacharparenleft}{\kern0pt}\isaconst{idv{\isacharunderscore}{\kern0pt}neg}\ {\isacharparenleft}{\kern0pt}\isaconst{idv{\isacharunderscore}{\kern0pt}G}\ \isavar{A}\ \isavar{u}\ \isavar{F}{\isacharparenright}{\kern0pt}\ {\isasymtriangleright}\ \isaconst{idv{\isacharunderscore}{\kern0pt}inst}\ {\isacharparenleft}{\kern0pt}\isaconst{id{\isadigit{1}}{\isacharunderscore}{\kern0pt}num}\ \isavar{n}{\isacharparenright}{\kern0pt}\ \isavar{F}\ {\isasymtriangleright}\ \isavar{{\isasymDelta}}{\isacharparenright}{\kern0pt}}%
}%
\SNIP{SIGA-Paper-Statements:thm:idw-l413-0}{%
\isakeywordONE{thm}\isamarkupfalse%
\ idw{\isacharunderscore}{\kern0pt}l{\isadigit{4}}{\isadigit{1}}{\isadigit{3}}%
\isanewline%
}%
\SNIP{SIGA-Paper-Statements:thm:idw-l413-1}{%
\isa{{\isasymlbrakk}\isaconst{idv{\isacharunderscore}{\kern0pt}cl}\ {\isadigit{1}}\ \isavar{F}{\isacharsemicolon}{\kern0pt}\ \isaconst{otw{\isacharunderscore}{\kern0pt}lvlt}\ {\isacharparenleft}{\kern0pt}\isaconst{Some}\ \isavar{u}{\isacharparenright}{\kern0pt}\ \isavar{{\isasymnu}}{\isasymrbrakk}\ {\isasymLongrightarrow}\ \isaconst{idw{\isacharunderscore}{\kern0pt}Do}\ \isavar{{\isasymnu}}\ {\isacharparenleft}{\kern0pt}\isaconst{idw{\isacharunderscore}{\kern0pt}add}\ {\isacharparenleft}{\kern0pt}\isaconst{idw{\isacharunderscore}{\kern0pt}kbv}\ \isavar{{\isasymnu}}\ {\isacharparenleft}{\kern0pt}\isaconst{idv{\isacharunderscore}{\kern0pt}len}\ \isavar{F}{\isacharparenright}{\kern0pt}{\isacharparenright}{\kern0pt}\ {\isacharparenleft}{\kern0pt}\isaconst{WP}\ {\isacharparenleft}{\kern0pt}\isaconst{Some}\ {\isacharparenleft}{\kern0pt}\isaconst{Suc}\ \isavar{u}{\isacharparenright}{\kern0pt}{\isacharparenright}{\kern0pt}\ \isaconst{WZ}\ \isaconst{WZ}{\isacharparenright}{\kern0pt}{\isacharparenright}{\kern0pt}\ {\isadigit{1}}\ {\isacharbraceleft}{\kern0pt}{\isacharbar}{\kern0pt}\isaconst{idv{\isacharunderscore}{\kern0pt}neg}\ {\isacharparenleft}{\kern0pt}\isaconst{idv{\isacharunderscore}{\kern0pt}G}\ \isavar{A}\ \isavar{u}\ \isavar{F}{\isacharparenright}{\kern0pt}{\isacharcomma}{\kern0pt}\ \isaconst{VNPA}\ \isavar{A}\ {\isacharparenleft}{\kern0pt}\isaconst{id{\isadigit{1}}{\isacharunderscore}{\kern0pt}num}\ \isavar{u}{\isacharparenright}{\kern0pt}\ {\isacharparenleft}{\kern0pt}\isaconst{id{\isadigit{1}}{\isacharunderscore}{\kern0pt}num}\ \isavar{n}{\isacharparenright}{\kern0pt}{\isacharcomma}{\kern0pt}\ \isaconst{idv{\isacharunderscore}{\kern0pt}inst}\ {\isacharparenleft}{\kern0pt}\isaconst{id{\isadigit{1}}{\isacharunderscore}{\kern0pt}num}\ \isavar{n}{\isacharparenright}{\kern0pt}\ \isavar{F}{\isacharbar}{\kern0pt}{\isacharbraceright}{\kern0pt}}%
}%
\SNIP{SIGA-Paper-Statements:thm:idw-l413-omega-0}{%
\isakeywordONE{thm}\isamarkupfalse%
\ idw{\isacharunderscore}{\kern0pt}l{\isadigit{4}}{\isadigit{1}}{\isadigit{3}}{\isacharunderscore}{\kern0pt}omega%
\isanewline%
}%
\SNIP{SIGA-Paper-Statements:thm:idw-l413-omega-1}{%
\isa{\isaconst{idv{\isacharunderscore}{\kern0pt}cl}\ {\isadigit{1}}\ \isavar{F}\ {\isasymLongrightarrow}\ \isaconst{idw{\isacharunderscore}{\kern0pt}Dw}\ {\isacharparenleft}{\kern0pt}\isaconst{idw{\isacharunderscore}{\kern0pt}add}\ {\isacharparenleft}{\kern0pt}\isaconst{idw{\isacharunderscore}{\kern0pt}kb}\ {\isacharparenleft}{\kern0pt}\isaconst{idv{\isacharunderscore}{\kern0pt}len}\ \isavar{F}{\isacharparenright}{\kern0pt}{\isacharparenright}{\kern0pt}\ {\isacharparenleft}{\kern0pt}\isaconst{WP}\ {\isacharparenleft}{\kern0pt}\isaconst{Some}\ {\isacharparenleft}{\kern0pt}\isaconst{Suc}\ \isavar{u}{\isacharparenright}{\kern0pt}{\isacharparenright}{\kern0pt}\ \isaconst{WZ}\ \isaconst{WZ}{\isacharparenright}{\kern0pt}{\isacharparenright}{\kern0pt}\ {\isadigit{1}}\ {\isacharbraceleft}{\kern0pt}{\isacharbar}{\kern0pt}\isaconst{idv{\isacharunderscore}{\kern0pt}neg}\ {\isacharparenleft}{\kern0pt}\isaconst{idv{\isacharunderscore}{\kern0pt}G}\ \isavar{A}\ \isavar{u}\ \isavar{F}{\isacharparenright}{\kern0pt}{\isacharcomma}{\kern0pt}\ \isaconst{VNPA}\ \isavar{A}\ {\isacharparenleft}{\kern0pt}\isaconst{id{\isadigit{1}}{\isacharunderscore}{\kern0pt}num}\ \isavar{u}{\isacharparenright}{\kern0pt}\ {\isacharparenleft}{\kern0pt}\isaconst{id{\isadigit{1}}{\isacharunderscore}{\kern0pt}num}\ \isavar{n}{\isacharparenright}{\kern0pt}{\isacharcomma}{\kern0pt}\ \isaconst{idv{\isacharunderscore}{\kern0pt}inst}\ {\isacharparenleft}{\kern0pt}\isaconst{id{\isadigit{1}}{\isacharunderscore}{\kern0pt}num}\ \isavar{n}{\isacharparenright}{\kern0pt}\ \isavar{F}{\isacharbar}{\kern0pt}{\isacharbraceright}{\kern0pt}}%
}%
\SNIP{SIGA-Paper-Statements:thm:idw-prop2-0}{%
\isakeywordONE{thm}\isamarkupfalse%
\ idw{\isacharunderscore}{\kern0pt}prop{\isadigit{2}}%
\isanewline%
}%
\SNIP{SIGA-Paper-Statements:thm:idw-prop2-1}{%
\isa{\isaconst{idv{\isacharunderscore}{\kern0pt}pl{\isadigit{1}}}\ \isavar{{\isasymGamma}}\ {\isasymLongrightarrow}\ {\isasymexists}\isabound{k}\ \isabound{M}{\isachardot}{\kern0pt}\ {\isasymforall}\isabound{d}\ \isabound{{\isasymsigma}}{\isachardot}{\kern0pt}\ {\isacharparenleft}{\kern0pt}{\isasymforall}\isabound{B}{\isacharbar}{\kern0pt}{\isasymin}{\isacharbar}{\kern0pt}\isavar{{\isasymGamma}}{\isachardot}{\kern0pt}\ \isaconst{idv{\isacharunderscore}{\kern0pt}cl}\ \isabound{d}\ \isabound{B}{\isacharparenright}{\kern0pt}\ {\isasymlongrightarrow}\ \isaconst{idw{\isacharunderscore}{\kern0pt}Do}\ \isavar{{\isasymnu}}\ {\isacharparenleft}{\kern0pt}\isaconst{idw{\isacharunderscore}{\kern0pt}kbv}\ \isavar{{\isasymnu}}\ \isabound{k}{\isacharparenright}{\kern0pt}\ \isabound{M}\ {\isacharparenleft}{\kern0pt}\isaconst{idv{\isacharunderscore}{\kern0pt}Nd}\ \isabound{d}\ \isabound{{\isasymsigma}}\ {\isacharbar}{\kern0pt}{\isasymunion}{\isacharbar}{\kern0pt}\ \isaconst{idv{\isacharunderscore}{\kern0pt}rcl}\ \isabound{{\isasymsigma}}\ {\isacharbar}{\kern0pt}{\isacharbackquote}{\kern0pt}{\isacharbar}{\kern0pt}\ \isavar{{\isasymGamma}}{\isacharparenright}{\kern0pt}}%
}%
\SNIP{SIGA-Paper-Statements:thm:idw-prop2-sent-0}{%
\isakeywordONE{thm}\isamarkupfalse%
\ idw{\isacharunderscore}{\kern0pt}prop{\isadigit{2}}{\isacharunderscore}{\kern0pt}sent%
\isanewline%
}%
\SNIP{SIGA-Paper-Statements:thm:idw-prop2-sent-1}{%
\isa{{\isasymlbrakk}\isaconst{idv{\isacharunderscore}{\kern0pt}pl{\isadigit{1}}}\ \isavar{{\isasymGamma}}{\isacharsemicolon}{\kern0pt}\ {\isasymforall}\isabound{B}{\isacharbar}{\kern0pt}{\isasymin}{\isacharbar}{\kern0pt}\isavar{{\isasymGamma}}{\isachardot}{\kern0pt}\ \isaconst{idv{\isacharunderscore}{\kern0pt}cl}\ {\isadigit{0}}\ \isabound{B}{\isasymrbrakk}\ {\isasymLongrightarrow}\ {\isasymexists}\isabound{k}\ \isabound{M}{\isachardot}{\kern0pt}\ \isaconst{idw{\isacharunderscore}{\kern0pt}Do}\ \isavar{{\isasymnu}}\ {\isacharparenleft}{\kern0pt}\isaconst{idw{\isacharunderscore}{\kern0pt}kbv}\ \isavar{{\isasymnu}}\ \isabound{k}{\isacharparenright}{\kern0pt}\ \isabound{M}\ {\isacharparenleft}{\kern0pt}\isaconst{idv{\isacharunderscore}{\kern0pt}rN}\ {\isacharbar}{\kern0pt}{\isacharbackquote}{\kern0pt}{\isacharbar}{\kern0pt}\ \isavar{{\isasymGamma}}{\isacharparenright}{\kern0pt}}%
}%
\SNIP{SIGA-Paper-Statements:thm:idw-ax-p2w-0}{%
\isakeywordONE{thm}\isamarkupfalse%
\ idw{\isacharunderscore}{\kern0pt}ax{\isacharunderscore}{\kern0pt}p{\isadigit{2}}w%
\isanewline%
}%
\SNIP{SIGA-Paper-Statements:thm:idw-ax-p2w-1}{%
\isa{{\isasymlbrakk}\isaconst{idv{\isacharunderscore}{\kern0pt}opwf}\ \isavar{A}{\isacharsemicolon}{\kern0pt}\ \isaconst{idv{\isacharunderscore}{\kern0pt}cl}\ {\isacharparenleft}{\kern0pt}\isaconst{Suc}\ {\isacharparenleft}{\kern0pt}\isaconst{Suc}\ \isavar{m}{\isacharparenright}{\kern0pt}{\isacharparenright}{\kern0pt}\ \isavar{G}{\isasymrbrakk}\ {\isasymLongrightarrow}\ \isaconst{idw{\isacharunderscore}{\kern0pt}Do}\ \isaconst{None}\ {\isacharparenleft}{\kern0pt}\isaconst{idw{\isacharunderscore}{\kern0pt}kbv}\ \isaconst{None}\ {\isacharparenleft}{\kern0pt}\isaconst{idv{\isacharunderscore}{\kern0pt}len}\ {\isacharparenleft}{\kern0pt}\isaconst{idv{\isacharunderscore}{\kern0pt}rN}\ \isavar{G}{\isacharparenright}{\kern0pt}\ {\isacharplus}{\kern0pt}\ {\isadigit{1}}{\isadigit{1}}\ {\isacharplus}{\kern0pt}\ {\isadigit{3}}\ {\isacharasterisk}{\kern0pt}\ \isavar{m}{\isacharparenright}{\kern0pt}{\isacharparenright}{\kern0pt}\ {\isadigit{1}}\ {\isacharbraceleft}{\kern0pt}{\isacharbar}{\kern0pt}\isaconst{idv{\isacharunderscore}{\kern0pt}rN}\ {\isacharparenleft}{\kern0pt}\isaconst{idv{\isacharunderscore}{\kern0pt}allc}\ \isavar{m}\ {\isacharparenleft}{\kern0pt}\isaconst{idw{\isacharunderscore}{\kern0pt}P{\isadigit{2}}w}\ \isavar{A}\ \isavar{G}{\isacharparenright}{\kern0pt}{\isacharparenright}{\kern0pt}{\isacharbar}{\kern0pt}{\isacharbraceright}{\kern0pt}}%
}%
\SNIP{SIGA-Paper-Statements:thm:idw-D-O5w-0}{%
\isakeywordONE{thm}\isamarkupfalse%
\ idw{\isacharunderscore}{\kern0pt}D{\isacharunderscore}{\kern0pt}O{\isadigit{5}}w%
\isanewline%
}%
\SNIP{SIGA-Paper-Statements:thm:idw-D-O5w-1}{%
\isa{{\isasymlbrakk}\isaconst{VNNat}\ {\isacharparenleft}{\kern0pt}\isaconst{id{\isadigit{1}}{\isacharunderscore}{\kern0pt}num}\ \isavar{u}{\isacharparenright}{\kern0pt}\ {\isacharbar}{\kern0pt}{\isasymin}{\isacharbar}{\kern0pt}\ \isavar{{\isasymGamma}}{\isacharsemicolon}{\kern0pt}\ \isaconst{idw{\isacharunderscore}{\kern0pt}Do}\ \isaconst{None}\ {\isacharparenleft}{\kern0pt}\isaconst{idw{\isacharunderscore}{\kern0pt}add}\ {\isacharparenleft}{\kern0pt}\isaconst{idw{\isacharunderscore}{\kern0pt}kbv}\ \isaconst{None}\ \isavar{k}{\isacharparenright}{\kern0pt}\ {\isacharparenleft}{\kern0pt}\isaconst{WP}\ {\isacharparenleft}{\kern0pt}\isaconst{Some}\ {\isacharparenleft}{\kern0pt}\isaconst{Suc}\ \isavar{u}{\isacharparenright}{\kern0pt}{\isacharparenright}{\kern0pt}\ \isaconst{WZ}\ \isaconst{WZ}{\isacharparenright}{\kern0pt}{\isacharparenright}{\kern0pt}\ \isavar{m}\ \isavar{{\isasymGamma}}{\isasymrbrakk}\ {\isasymLongrightarrow}\ \isaconst{idw{\isacharunderscore}{\kern0pt}Do}\ \isaconst{None}\ {\isacharparenleft}{\kern0pt}\isaconst{idw{\isacharunderscore}{\kern0pt}kbv}\ \isaconst{None}\ {\isacharparenleft}{\kern0pt}\isaconst{Suc}\ \isavar{k}{\isacharparenright}{\kern0pt}{\isacharparenright}{\kern0pt}\ \isavar{m}\ \isavar{{\isasymGamma}}}%
}%
\SNIP{SIGA-Paper-Statements:thm:idw-prop1w-0}{%
\isakeywordONE{thm}\isamarkupfalse%
\ idw{\isacharunderscore}{\kern0pt}prop{\isadigit{1}}w%
\isanewline%
}%
\SNIP{SIGA-Paper-Statements:thm:idw-prop1w-1}{%
\isa{\isaconst{idw{\isacharunderscore}{\kern0pt}ax}\ \isavar{B}\ {\isasymLongrightarrow}\ {\isasymexists}\isabound{k}{\isachardot}{\kern0pt}\ \isaconst{idw{\isacharunderscore}{\kern0pt}Do}\ \isaconst{None}\ {\isacharparenleft}{\kern0pt}\isaconst{idw{\isacharunderscore}{\kern0pt}kbv}\ \isaconst{None}\ \isabound{k}{\isacharparenright}{\kern0pt}\ {\isadigit{1}}\ {\isacharbraceleft}{\kern0pt}{\isacharbar}{\kern0pt}\isaconst{idv{\isacharunderscore}{\kern0pt}rN}\ \isavar{B}{\isacharbar}{\kern0pt}{\isacharbraceright}{\kern0pt}}%
}%
\SNIP{SIGA-Paper-Statements:thm:idw-l414-0}{%
\isakeywordONE{thm}\isamarkupfalse%
\ idw{\isacharunderscore}{\kern0pt}l{\isadigit{4}}{\isadigit{1}}{\isadigit{4}}%
\isanewline%
}%
\SNIP{SIGA-Paper-Statements:thm:idw-l414-1}{%
\isa{\isaconst{idw{\isacharunderscore}{\kern0pt}prv}\ \isavar{A}\ {\isasymLongrightarrow}\ {\isasymexists}\isabound{k}{\isachardot}{\kern0pt}\ \isaconst{idw{\isacharunderscore}{\kern0pt}Dw}\ {\isacharparenleft}{\kern0pt}\isaconst{idw{\isacharunderscore}{\kern0pt}kb}\ \isabound{k}{\isacharparenright}{\kern0pt}\ \isabound{k}\ {\isacharbraceleft}{\kern0pt}{\isacharbar}{\kern0pt}\isaconst{idv{\isacharunderscore}{\kern0pt}rN}\ \isavar{A}{\isacharbar}{\kern0pt}{\isacharbraceright}{\kern0pt}}%
}%
\SNIP{SIGA-Paper-Statements:thm:idw-l414-1-0}{%
\isakeywordONE{thm}\isamarkupfalse%
\ idw{\isacharunderscore}{\kern0pt}l{\isadigit{4}}{\isadigit{1}}{\isadigit{4}}{\isacharunderscore}{\kern0pt}{\isadigit{1}}%
\isanewline%
}%
\SNIP{SIGA-Paper-Statements:thm:idw-l414-1-1}{%
\isa{\isaconst{idw{\isacharunderscore}{\kern0pt}prv}\ \isavar{A}\ {\isasymLongrightarrow}\ {\isasymexists}\isabound{j}{\isachardot}{\kern0pt}\ \isabound{j}\ {\isasymnoteq}\ {\isadigit{0}}\ {\isasymand}\ \isaconst{idw{\isacharunderscore}{\kern0pt}Dw}\ {\isacharparenleft}{\kern0pt}\isaconst{b{\isadigit{8}}{\isadigit{7}}cw{\isacharunderscore}{\kern0pt}D}\ \isabound{j}\ \isaconst{WZ}{\isacharparenright}{\kern0pt}\ {\isadigit{1}}\ {\isacharbraceleft}{\kern0pt}{\isacharbar}{\kern0pt}\isaconst{idv{\isacharunderscore}{\kern0pt}rN}\ \isavar{A}{\isacharbar}{\kern0pt}{\isacharbraceright}{\kern0pt}}%
}%
\SNIP{SIGA-Paper-Statements:thm:idw-cuts-0}{%
\isakeywordONE{thm}\isamarkupfalse%
\ idw{\isacharunderscore}{\kern0pt}cuts%
\isanewline%
}%
\SNIP{SIGA-Paper-Statements:thm:idw-cuts-1}{%
\isa{{\isasymlbrakk}{\isasymforall}\isabound{B}{\isasymin}\isaconst{set}\ \isavar{As}{\isachardot}{\kern0pt}\ \isaconst{idw{\isacharunderscore}{\kern0pt}ax}\ \isabound{B}{\isacharsemicolon}{\kern0pt}\ \isaconst{idw{\isacharunderscore}{\kern0pt}Do}\ \isaconst{None}\ {\isacharparenleft}{\kern0pt}\isaconst{idw{\isacharunderscore}{\kern0pt}kbv}\ \isaconst{None}\ \isavar{k}{\isacharparenright}{\kern0pt}\ \isavar{M}\ {\isacharparenleft}{\kern0pt}\isavar{{\isasymDelta}}\ {\isacharbar}{\kern0pt}{\isasymunion}{\isacharbar}{\kern0pt}\ \isaconst{fset{\isacharunderscore}{\kern0pt}of{\isacharunderscore}{\kern0pt}list}\ {\isacharparenleft}{\kern0pt}\isaconst{map}\ {\isacharparenleft}{\kern0pt}{\isasymlambda}\isabound{B}{\isachardot}{\kern0pt}\ \isaconst{idv{\isacharunderscore}{\kern0pt}neg}\ {\isacharparenleft}{\kern0pt}\isaconst{idv{\isacharunderscore}{\kern0pt}rN}\ \isabound{B}{\isacharparenright}{\kern0pt}{\isacharparenright}{\kern0pt}\ \isavar{As}{\isacharparenright}{\kern0pt}{\isacharparenright}{\kern0pt}{\isasymrbrakk}\ {\isasymLongrightarrow}\ {\isasymexists}\isabound{k{\isacharprime}{\kern0pt}}\ \isabound{M{\isacharprime}{\kern0pt}}{\isachardot}{\kern0pt}\ \isaconst{idw{\isacharunderscore}{\kern0pt}Do}\ \isaconst{None}\ {\isacharparenleft}{\kern0pt}\isaconst{idw{\isacharunderscore}{\kern0pt}kbv}\ \isaconst{None}\ \isabound{k{\isacharprime}{\kern0pt}}{\isacharparenright}{\kern0pt}\ \isabound{M{\isacharprime}{\kern0pt}}\ \isavar{{\isasymDelta}}}%
}%
\SNIP{SIGA-Paper-Statements:thm:idw-RB87W-def-0}{%
\isakeywordONE{thm}\isamarkupfalse%
\ idw{\isacharunderscore}{\kern0pt}RB{\isadigit{8}}{\isadigit{7}}W{\isacharunderscore}{\kern0pt}def%
\isanewline%
}%
\SNIP{SIGA-Paper-Statements:thm:idw-RB87W-def-1}{%
\isa{\isaconst{idw{\isacharunderscore}{\kern0pt}RB{\isadigit{8}}{\isadigit{7}}W}\ \isavar{xs}\ {\isacharequal}{\kern0pt}\ {\isacharparenleft}{\kern0pt}\isaconst{cpy}\ {\isacharparenleft}{\kern0pt}\isaconst{pr{\isadigit{2}}fi}\ \isaconst{rga{\isachardot}{\kern0pt}seqWIdx}\ {\isacharparenleft}{\kern0pt}\isavar{xs}\ {\isacharbang}{\kern0pt}\ {\isadigit{0}}{\isacharparenright}{\kern0pt}\ {\isacharparenleft}{\kern0pt}\isavar{xs}\ {\isacharbang}{\kern0pt}\ {\isadigit{1}}{\isacharparenright}{\kern0pt}{\isacharparenright}{\kern0pt}\ {\isacharequal}{\kern0pt}\ {\isadigit{0}}{\isacharparenright}{\kern0pt}}%
}%
\SNIP{SIGA-Paper-Statements:thm:idw-B87SW-def-0}{%
\isakeywordONE{thm}\isamarkupfalse%
\ idw{\isacharunderscore}{\kern0pt}B{\isadigit{8}}{\isadigit{7}}SW{\isacharunderscore}{\kern0pt}def%
\isanewline%
}%
\SNIP{SIGA-Paper-Statements:thm:idw-B87SW-def-1}{%
\isa{\isaconst{idw{\isacharunderscore}{\kern0pt}B{\isadigit{8}}{\isadigit{7}}SW}\ {\isacharequal}{\kern0pt}\ \isaconst{VAll}\ {\isacharparenleft}{\kern0pt}\isaconst{VEx}\ {\isacharparenleft}{\kern0pt}\isaconst{VR}\ \isaconst{idw{\isacharunderscore}{\kern0pt}RB{\isadigit{8}}{\isadigit{7}}W}\ {\isacharbrackleft}{\kern0pt}\isaconst{TV}\ {\isadigit{1}}{\isacharcomma}{\kern0pt}\ \isaconst{TV}\ {\isadigit{0}}{\isacharbrackright}{\kern0pt}{\isacharparenright}{\kern0pt}{\isacharparenright}{\kern0pt}}%
}%
\SNIP{SIGA-Paper-Statements:thm:idw-B87TW-def-0}{%
\isakeywordONE{thm}\isamarkupfalse%
\ idw{\isacharunderscore}{\kern0pt}B{\isadigit{8}}{\isadigit{7}}TW{\isacharunderscore}{\kern0pt}def%
\isanewline%
}%
\SNIP{SIGA-Paper-Statements:thm:idw-B87TW-def-1}{%
\isa{\isaconst{idw{\isacharunderscore}{\kern0pt}B{\isadigit{8}}{\isadigit{7}}TW}\ {\isacharequal}{\kern0pt}\ \isaconst{idv{\isacharunderscore}{\kern0pt}Tsh}\ \isaconst{idw{\isacharunderscore}{\kern0pt}RB{\isadigit{8}}{\isadigit{7}}W}}%
}%
\SNIP{SIGA-Paper-Statements:thm:idw-thm40-0}{%
\isakeywordONE{thm}\isamarkupfalse%
\ idw{\isacharunderscore}{\kern0pt}thm{\isadigit{4}}{\isadigit{0}}%
\isanewline%
}%
\SNIP{SIGA-Paper-Statements:thm:idw-thm40-1}{%
\isa{{\isasymlbrakk}\isaconst{idw{\isacharunderscore}{\kern0pt}prv}\ {\isacharparenleft}{\kern0pt}\isaconst{VAll}\ {\isacharparenleft}{\kern0pt}\isaconst{VEx}\ \isavar{{\isasymphi}}{\isacharparenright}{\kern0pt}{\isacharparenright}{\kern0pt}{\isacharsemicolon}{\kern0pt}\ \isaconst{idv{\isacharunderscore}{\kern0pt}sig{\isadigit{1}}}\ \isavar{{\isasymphi}}{\isasymrbrakk}\ {\isasymLongrightarrow}\ {\isasymexists}\isabound{p}{\isachardot}{\kern0pt}\ {\isasymforall}\isabound{n}{\isasymge}\isabound{p}{\isachardot}{\kern0pt}\ {\isasymexists}\isabound{k}{\isacharless}{\kern0pt}\isaconst{b{\isadigit{8}}{\isadigit{7}}cw{\isacharunderscore}{\kern0pt}H}\ {\isacharparenleft}{\kern0pt}\isaconst{b{\isadigit{8}}{\isadigit{7}}cw{\isacharunderscore}{\kern0pt}c}\ \isabound{n}{\isacharparenright}{\kern0pt}\ {\isadigit{1}}{\isachardot}{\kern0pt}\ \isaconst{idv{\isacharunderscore}{\kern0pt}true}\ {\isacharparenleft}{\kern0pt}\isaconst{idv{\isacharunderscore}{\kern0pt}inst}\ {\isacharparenleft}{\kern0pt}\isaconst{id{\isadigit{1}}{\isacharunderscore}{\kern0pt}num}\ \isabound{n}{\isacharparenright}{\kern0pt}\ {\isacharparenleft}{\kern0pt}\isaconst{idv{\isacharunderscore}{\kern0pt}inst}\ {\isacharparenleft}{\kern0pt}\isaconst{id{\isadigit{1}}{\isacharunderscore}{\kern0pt}num}\ \isabound{k}{\isacharparenright}{\kern0pt}\ \isavar{{\isasymphi}}{\isacharparenright}{\kern0pt}{\isacharparenright}{\kern0pt}}%
}%
\SNIP{SIGA-Paper-Statements:thm:idw-shift-0}{%
\isakeywordONE{thm}\isamarkupfalse%
\ idw{\isacharunderscore}{\kern0pt}shift%
\isanewline%
}%
\SNIP{SIGA-Paper-Statements:thm:idw-shift-1}{%
\isa{\isaconst{idw{\isacharunderscore}{\kern0pt}prv}\ {\isacharparenleft}{\kern0pt}\isaconst{VAll}\ {\isacharparenleft}{\kern0pt}\isaconst{VEx}\ {\isacharparenleft}{\kern0pt}\isaconst{VR}\ \isavar{P}\ {\isacharbrackleft}{\kern0pt}\isaconst{TV}\ {\isadigit{1}}{\isacharcomma}{\kern0pt}\ \isaconst{TV}\ {\isadigit{0}}{\isacharbrackright}{\kern0pt}{\isacharparenright}{\kern0pt}{\isacharparenright}{\kern0pt}{\isacharparenright}{\kern0pt}\ {\isasymLongrightarrow}\ \isaconst{idw{\isacharunderscore}{\kern0pt}prv}\ {\isacharparenleft}{\kern0pt}\isaconst{idv{\isacharunderscore}{\kern0pt}Tsh}\ \isavar{P}{\isacharparenright}{\kern0pt}}%
}%
\SNIP{SIGA-Paper-Statements:thm:idw-Tsh-bound-0}{%
\isakeywordONE{thm}\isamarkupfalse%
\ idw{\isacharunderscore}{\kern0pt}Tsh{\isacharunderscore}{\kern0pt}bound%
\isanewline%
}%
\SNIP{SIGA-Paper-Statements:thm:idw-Tsh-bound-1}{%
\isa{\isaconst{idw{\isacharunderscore}{\kern0pt}prv}\ {\isacharparenleft}{\kern0pt}\isaconst{idv{\isacharunderscore}{\kern0pt}Tsh}\ \isavar{P}{\isacharparenright}{\kern0pt}\ {\isasymLongrightarrow}\ {\isasymexists}\isabound{p}{\isachardot}{\kern0pt}\ {\isasymforall}\isabound{n}{\isasymge}\isabound{p}{\isachardot}{\kern0pt}\ {\isasymexists}\isabound{j}{\isacharless}{\kern0pt}\isaconst{b{\isadigit{8}}{\isadigit{7}}cw{\isacharunderscore}{\kern0pt}H}\ {\isacharparenleft}{\kern0pt}\isaconst{b{\isadigit{8}}{\isadigit{7}}cw{\isacharunderscore}{\kern0pt}c}\ \isabound{n}{\isacharparenright}{\kern0pt}\ {\isadigit{1}}{\isachardot}{\kern0pt}\ {\isasymexists}\isabound{m}{\isachardot}{\kern0pt}\ \isabound{m}\ {\isacharplus}{\kern0pt}\ {\isadigit{1}}\ {\isacharequal}{\kern0pt}\ \isabound{j}\ {\isasymand}\ \isavar{P}\ {\isacharbrackleft}{\kern0pt}\isaconst{Suc}\ \isabound{n}{\isacharcomma}{\kern0pt}\ \isabound{m}{\isacharbrackright}{\kern0pt}}%
}%
\SNIP{SIGA-Paper-Statements:thm:idw-not-B87W-0}{%
\isakeywordONE{thm}\isamarkupfalse%
\ idw{\isacharunderscore}{\kern0pt}not{\isacharunderscore}{\kern0pt}B{\isadigit{8}}{\isadigit{7}}W%
\isanewline%
}%
\SNIP{SIGA-Paper-Statements:thm:idw-not-B87W-1}{%
\isa{{\isasymnot}\ \isaconst{idw{\isacharunderscore}{\kern0pt}prv}\ \isaconst{idw{\isacharunderscore}{\kern0pt}B{\isadigit{8}}{\isadigit{7}}TW}\ {\isasymand}\ {\isasymnot}\ \isaconst{idw{\isacharunderscore}{\kern0pt}prv}\ \isaconst{idw{\isacharunderscore}{\kern0pt}B{\isadigit{8}}{\isadigit{7}}SW}}%
}%
\SNIP{SIGA-Paper-Statements:thm:idw-prv-of-idu-0}{%
\isakeywordONE{thm}\isamarkupfalse%
\ idw{\isacharunderscore}{\kern0pt}prv{\isacharunderscore}{\kern0pt}of{\isacharunderscore}{\kern0pt}idu%
\isanewline%
}%
\SNIP{SIGA-Paper-Statements:thm:idw-prv-of-idu-1}{%
\isa{\isaconst{idu{\isacharunderscore}{\kern0pt}prv}\ \isavar{A}\ {\isasymLongrightarrow}\ \isaconst{idw{\isacharunderscore}{\kern0pt}prv}\ \isavar{A}}%
}%
\SNIP{SIGA-Paper-Statements:thm:idw-not-B87W-idu-0}{%
\isakeywordONE{thm}\isamarkupfalse%
\ idw{\isacharunderscore}{\kern0pt}not{\isacharunderscore}{\kern0pt}B{\isadigit{8}}{\isadigit{7}}W{\isacharunderscore}{\kern0pt}idu%
\isanewline%
}%
\SNIP{SIGA-Paper-Statements:thm:idw-not-B87W-idu-1}{%
\isa{{\isasymnot}\ \isaconst{idu{\isacharunderscore}{\kern0pt}prv}\ \isaconst{idw{\isacharunderscore}{\kern0pt}B{\isadigit{8}}{\isadigit{7}}TW}\ {\isasymand}\ {\isasymnot}\ \isaconst{idu{\isacharunderscore}{\kern0pt}prv}\ \isaconst{idw{\isacharunderscore}{\kern0pt}B{\isadigit{8}}{\isadigit{7}}SW}}%
}%
\SNIP{SIGA-Paper-Statements:thm:idw-prv-consistent-0}{%
\isakeywordONE{thm}\isamarkupfalse%
\ idw{\isacharunderscore}{\kern0pt}prv{\isacharunderscore}{\kern0pt}consistent%
\isanewline%
}%
\SNIP{SIGA-Paper-Statements:thm:idw-prv-consistent-1}{%
\isa{{\isasymnot}\ {\isacharparenleft}{\kern0pt}\isaconst{idw{\isacharunderscore}{\kern0pt}prv}\ \isavar{A}\ {\isasymand}\ \isaconst{idw{\isacharunderscore}{\kern0pt}prv}\ {\isacharparenleft}{\kern0pt}\isaconst{idv{\isacharunderscore}{\kern0pt}neg}\ \isavar{A}{\isacharparenright}{\kern0pt}{\isacharparenright}{\kern0pt}}%
}%
\SNIP{SIGA-Paper-Statements:thm:idw-prv-ctrl-0}{%
\isakeywordONE{thm}\isamarkupfalse%
\ idw{\isacharunderscore}{\kern0pt}prv{\isacharunderscore}{\kern0pt}ctrl%
\isanewline%
}%
\SNIP{SIGA-Paper-Statements:thm:idw-prv-ctrl-1}{%
\isa{\isaconst{idw{\isacharunderscore}{\kern0pt}prv}\ {\isacharparenleft}{\kern0pt}\isaconst{VAll}\ {\isacharparenleft}{\kern0pt}\isaconst{VEx}\ {\isacharparenleft}{\kern0pt}\isaconst{VR}\ \isaconst{idv{\isacharunderscore}{\kern0pt}Eq}\ {\isacharbrackleft}{\kern0pt}\isaconst{TV}\ {\isadigit{1}}{\isacharcomma}{\kern0pt}\ \isaconst{TV}\ {\isadigit{0}}{\isacharbrackright}{\kern0pt}{\isacharparenright}{\kern0pt}{\isacharparenright}{\kern0pt}{\isacharparenright}{\kern0pt}}%
}%
\SNIP{SIGA-Paper-Statements:thm:idw-thm40-ctrl-0}{%
\isakeywordONE{thm}\isamarkupfalse%
\ idw{\isacharunderscore}{\kern0pt}thm{\isadigit{4}}{\isadigit{0}}{\isacharunderscore}{\kern0pt}ctrl%
\isanewline%
}%
\SNIP{SIGA-Paper-Statements:thm:idw-thm40-ctrl-1}{%
\isa{{\isasymexists}\isabound{p}{\isachardot}{\kern0pt}\ {\isasymforall}\isabound{n}{\isasymge}\isabound{p}{\isachardot}{\kern0pt}\ {\isasymexists}\isabound{k}{\isacharless}{\kern0pt}\isaconst{b{\isadigit{8}}{\isadigit{7}}cw{\isacharunderscore}{\kern0pt}H}\ {\isacharparenleft}{\kern0pt}\isaconst{b{\isadigit{8}}{\isadigit{7}}cw{\isacharunderscore}{\kern0pt}c}\ \isabound{n}{\isacharparenright}{\kern0pt}\ {\isadigit{1}}{\isachardot}{\kern0pt}\ \isaconst{idv{\isacharunderscore}{\kern0pt}true}\ {\isacharparenleft}{\kern0pt}\isaconst{idv{\isacharunderscore}{\kern0pt}inst}\ {\isacharparenleft}{\kern0pt}\isaconst{id{\isadigit{1}}{\isacharunderscore}{\kern0pt}num}\ \isabound{n}{\isacharparenright}{\kern0pt}\ {\isacharparenleft}{\kern0pt}\isaconst{idv{\isacharunderscore}{\kern0pt}inst}\ {\isacharparenleft}{\kern0pt}\isaconst{id{\isadigit{1}}{\isacharunderscore}{\kern0pt}num}\ \isabound{k}{\isacharparenright}{\kern0pt}\ {\isacharparenleft}{\kern0pt}\isaconst{VR}\ \isaconst{idv{\isacharunderscore}{\kern0pt}Eq}\ {\isacharbrackleft}{\kern0pt}\isaconst{TV}\ {\isadigit{1}}{\isacharcomma}{\kern0pt}\ \isaconst{TV}\ {\isadigit{0}}{\isacharbrackright}{\kern0pt}{\isacharparenright}{\kern0pt}{\isacharparenright}{\kern0pt}{\isacharparenright}{\kern0pt}}%
}%
\SNIP{SIGA-Paper-Statements:thm:idw-prv-sent-ctrl-0}{%
\isakeywordONE{thm}\isamarkupfalse%
\ idw{\isacharunderscore}{\kern0pt}prv{\isacharunderscore}{\kern0pt}sent{\isacharunderscore}{\kern0pt}ctrl%
\isanewline%
}%
\SNIP{SIGA-Paper-Statements:thm:idw-prv-sent-ctrl-1}{%
\isa{{\isasymnot}\ \isaconst{idw{\isacharunderscore}{\kern0pt}prv}\ {\isacharparenleft}{\kern0pt}\isaconst{VR}\ {\isacharparenleft}{\kern0pt}{\isasymlambda}{\isacharunderscore}{\kern0pt}{\isachardot}{\kern0pt}\ \isaconst{False}{\isacharparenright}{\kern0pt}\ {\isacharbrackleft}{\kern0pt}{\isacharbrackright}{\kern0pt}{\isacharparenright}{\kern0pt}}%
}%
\SNIP{SIGA-Paper-Statements:thm:idw-Tsh-ctrl-0}{%
\isakeywordONE{thm}\isamarkupfalse%
\ idw{\isacharunderscore}{\kern0pt}Tsh{\isacharunderscore}{\kern0pt}ctrl%
\isanewline%
}%
\SNIP{SIGA-Paper-Statements:thm:idw-Tsh-ctrl-1}{%
\isa{\isaconst{idw{\isacharunderscore}{\kern0pt}prv}\ {\isacharparenleft}{\kern0pt}\isaconst{idv{\isacharunderscore}{\kern0pt}Tsh}\ \isaconst{idv{\isacharunderscore}{\kern0pt}Eq}{\isacharparenright}{\kern0pt}}%
}%
\SNIP{SIGA-Paper-Statements:thm:idw-Tk-ctrl-0}{%
\isakeywordONE{thm}\isamarkupfalse%
\ idw{\isacharunderscore}{\kern0pt}Tk{\isacharunderscore}{\kern0pt}ctrl%
\isanewline%
}%
\SNIP{SIGA-Paper-Statements:thm:idw-Tk-ctrl-1}{%
\isa{\isaconst{idw{\isacharunderscore}{\kern0pt}prv}\ {\isacharparenleft}{\kern0pt}\isaconst{idv{\isacharunderscore}{\kern0pt}Tk}\ \isaconst{idv{\isacharunderscore}{\kern0pt}ctlR}\ \isavar{w}{\isacharparenright}{\kern0pt}}%
}%
\SNIP{SIGA-Paper-Statements:thm:idw-p2w-ctrl-0}{%
\isakeywordONE{thm}\isamarkupfalse%
\ idw{\isacharunderscore}{\kern0pt}p{\isadigit{2}}w{\isacharunderscore}{\kern0pt}ctrl%
\isanewline%
}%
\SNIP{SIGA-Paper-Statements:thm:idw-p2w-ctrl-1}{%
\isa{\isaconst{idw{\isacharunderscore}{\kern0pt}ax}\ {\isacharparenleft}{\kern0pt}\isaconst{idw{\isacharunderscore}{\kern0pt}P{\isadigit{2}}w}\ \isaconst{idv{\isacharunderscore}{\kern0pt}opX}\ \isaconst{idw{\isacharunderscore}{\kern0pt}Gst}{\isacharparenright}{\kern0pt}\ {\isasymand}\ \isaconst{idw{\isacharunderscore}{\kern0pt}prv}\ {\isacharparenleft}{\kern0pt}\isaconst{idw{\isacharunderscore}{\kern0pt}P{\isadigit{2}}w}\ \isaconst{idv{\isacharunderscore}{\kern0pt}opX}\ \isaconst{idw{\isacharunderscore}{\kern0pt}Gst}{\isacharparenright}{\kern0pt}}%
}%
\SNIP{SIGA-Paper-Statements:thm:idw-Gst-stage-0}{%
\isakeywordONE{thm}\isamarkupfalse%
\ idw{\isacharunderscore}{\kern0pt}Gst{\isacharunderscore}{\kern0pt}stage%
\isanewline%
}%
\SNIP{SIGA-Paper-Statements:thm:idw-Gst-stage-1}{%
\isa{{\isasymnot}\ \isaconst{idv{\isacharunderscore}{\kern0pt}cl}\ {\isadigit{1}}\ \isaconst{idw{\isacharunderscore}{\kern0pt}Gst}\isasep\isanewline
}%
\SNIP{SIGA-Paper-Statements:thm:idw-Gst-stage-2}{%
\isaconst{idv{\isacharunderscore}{\kern0pt}cl}\ {\isadigit{2}}\ \isaconst{idw{\isacharunderscore}{\kern0pt}Gst}}%
}%
\SNIP{SIGA-Paper-Statements:thm:b87w-embq-rho-0}{%
\isakeywordONE{thm}\isamarkupfalse%
\ b{\isadigit{8}}{\isadigit{7}}w{\isacharunderscore}{\kern0pt}embq{\isacharunderscore}{\kern0pt}rho%
\isanewline%
}%
\SNIP{SIGA-Paper-Statements:thm:b87w-embq-rho-1}{%
\isa{\isaconst{b{\isadigit{8}}{\isadigit{7}}w{\isacharunderscore}{\kern0pt}flt}\ \isavar{L}\ \isavar{x}\ {\isasymLongrightarrow}\ \isaconst{b{\isadigit{8}}{\isadigit{7}}w{\isacharunderscore}{\kern0pt}embq}\ \isavar{L}\ {\isacharparenleft}{\kern0pt}\isaconst{b{\isadigit{8}}{\isadigit{7}}w{\isacharunderscore}{\kern0pt}rho}\ \isavar{L}\ \isavar{x}{\isacharparenright}{\kern0pt}\ {\isacharequal}{\kern0pt}\ \isaconst{b{\isadigit{8}}{\isadigit{7}}w{\isacharunderscore}{\kern0pt}embw}\ \isavar{x}}%
}%
\SNIP{SIGA-Paper-Statements:thm:b87w-seq-valid-0}{%
\isakeywordONE{thm}\isamarkupfalse%
\ b{\isadigit{8}}{\isadigit{7}}w{\isacharunderscore}{\kern0pt}seq{\isacharunderscore}{\kern0pt}valid%
\isanewline%
}%
\SNIP{SIGA-Paper-Statements:thm:b87w-seq-valid-1}{%
\isa{\isaconst{otw{\isacharunderscore}{\kern0pt}valid}\ {\isacharparenleft}{\kern0pt}\isaconst{b{\isadigit{8}}{\isadigit{7}}w{\isacharunderscore}{\kern0pt}seq}\ \isavar{n}\ \isavar{j}{\isacharparenright}{\kern0pt}}%
}%
\SNIP{SIGA-Paper-Statements:thm:b87w-embw-lt-0}{%
\isakeywordONE{thm}\isamarkupfalse%
\ b{\isadigit{8}}{\isadigit{7}}w{\isacharunderscore}{\kern0pt}embw{\isacharunderscore}{\kern0pt}lt%
\isanewline%
}%
\SNIP{SIGA-Paper-Statements:thm:b87w-embw-lt-1}{%
\isa{\isaconst{otq{\isacharunderscore}{\kern0pt}lt}\ {\isacharparenleft}{\kern0pt}\isaconst{b{\isadigit{8}}{\isadigit{7}}w{\isacharunderscore}{\kern0pt}embw}\ \isavar{x}{\isacharparenright}{\kern0pt}\ {\isacharparenleft}{\kern0pt}\isaconst{b{\isadigit{8}}{\isadigit{7}}w{\isacharunderscore}{\kern0pt}embw}\ \isavar{y}{\isacharparenright}{\kern0pt}\ {\isacharequal}{\kern0pt}\ \isaconst{otw{\isacharunderscore}{\kern0pt}lt}\ \isavar{x}\ \isavar{y}}%
}%
\SNIP{SIGA-Paper-Statements:context:rga+64-0}{%
\isakeywordONE{context}\isamarkupfalse%
\ rga%
}%
\SNIP{SIGA-Paper-Statements:thm:pr2fi-oEmbQ-code-0}{%
\isakeywordONE{thm}\isamarkupfalse%
\ pr{\isadigit{2}}fi{\isacharunderscore}{\kern0pt}oEmbQ{\isacharunderscore}{\kern0pt}code%
\isanewline%
}%
\SNIP{SIGA-Paper-Statements:thm:pr2fi-oEmbQ-code-1}{%
\isa{\isaconst{pr{\isadigit{2}}fi}\ \isaconst{embQIdx}\ \isavar{L}\ \isavar{z}\ {\isacharequal}{\kern0pt}\ \isaconst{otq{\isacharunderscore}{\kern0pt}code}\ {\isacharparenleft}{\kern0pt}\isaconst{b{\isadigit{8}}{\isadigit{7}}w{\isacharunderscore}{\kern0pt}embq}\ \isavar{L}\ {\isacharparenleft}{\kern0pt}\isaconst{ot{\isacharunderscore}{\kern0pt}dec}\ \isavar{z}{\isacharparenright}{\kern0pt}{\isacharparenright}{\kern0pt}}%
}%
\SNIP{SIGA-Paper-Statements:thm:sgcw-od-read-0}{%
\isakeywordONE{thm}\isamarkupfalse%
\ sgcw{\isacharunderscore}{\kern0pt}od{\isacharunderscore}{\kern0pt}read%
\isanewline%
}%
\SNIP{SIGA-Paper-Statements:thm:sgcw-od-read-1}{%
\isa{\isaconst{pr{\isadigit{2}}fi}\ \isaconst{odWIdx}\ {\isadigit{0}}\ {\isacharparenleft}{\kern0pt}\isaconst{pr{\isadigit{2}}fi}\ \isaconst{seqWIdx}\ \isavar{n}\ \isavar{j}{\isacharparenright}{\kern0pt}\ {\isacharequal}{\kern0pt}\ \isaconst{otq{\isacharunderscore}{\kern0pt}code}\ {\isacharparenleft}{\kern0pt}\isaconst{b{\isadigit{8}}{\isadigit{7}}w{\isacharunderscore}{\kern0pt}embw}\ {\isacharparenleft}{\kern0pt}\isaconst{b{\isadigit{8}}{\isadigit{7}}w{\isacharunderscore}{\kern0pt}seq}\ \isavar{n}\ \isavar{j}{\isacharparenright}{\kern0pt}{\isacharparenright}{\kern0pt}}%
}%
\SNIP{SIGA-Paper-Statements:thm:sgcw-od-pjp-0}{%
\isakeywordONE{thm}\isamarkupfalse%
\ sgcw{\isacharunderscore}{\kern0pt}od{\isacharunderscore}{\kern0pt}pjp%
\isanewline%
}%
\SNIP{SIGA-Paper-Statements:thm:sgcw-od-pjp-1}{%
\isa{\isaconst{pjp}\ \isaconst{otqVIdx}\ {\isacharparenleft}{\kern0pt}\isaconst{otq{\isacharunderscore}{\kern0pt}code}\ {\isacharparenleft}{\kern0pt}\isaconst{b{\isadigit{8}}{\isadigit{7}}w{\isacharunderscore}{\kern0pt}embw}\ {\isacharparenleft}{\kern0pt}\isaconst{b{\isadigit{8}}{\isadigit{7}}w{\isacharunderscore}{\kern0pt}seq}\ \isavar{n}\ \isavar{j}{\isacharparenright}{\kern0pt}{\isacharparenright}{\kern0pt}{\isacharparenright}{\kern0pt}\ {\isacharequal}{\kern0pt}\ \isaconst{otq{\isacharunderscore}{\kern0pt}code}\ {\isacharparenleft}{\kern0pt}\isaconst{b{\isadigit{8}}{\isadigit{7}}w{\isacharunderscore}{\kern0pt}embw}\ {\isacharparenleft}{\kern0pt}\isaconst{b{\isadigit{8}}{\isadigit{7}}w{\isacharunderscore}{\kern0pt}seq}\ \isavar{n}\ \isavar{j}{\isacharparenright}{\kern0pt}{\isacharparenright}{\kern0pt}}%
}%
\SNIP{SIGA-Paper-Statements:thm:b87cw-lt-read-0}{%
\isakeywordONE{thm}\isamarkupfalse%
\ b{\isadigit{8}}{\isadigit{7}}cw{\isacharunderscore}{\kern0pt}lt{\isacharunderscore}{\kern0pt}read%
\isanewline%
}%
\SNIP{SIGA-Paper-Statements:thm:b87cw-lt-read-1}{%
\isa{{\isacharparenleft}{\kern0pt}\isaconst{pr{\isadigit{2}}fi}\ {\isacharparenleft}{\kern0pt}\isaconst{pjLtIdx}\ \isaconst{otqVIdx}\ \isaconst{otq{\isadigit{3}}Idx}{\isacharparenright}{\kern0pt}\ {\isacharparenleft}{\kern0pt}\isaconst{pr{\isadigit{2}}fi}\ \isaconst{odWIdx}\ {\isadigit{0}}\ {\isacharparenleft}{\kern0pt}\isaconst{pr{\isadigit{2}}fi}\ \isaconst{seqWIdx}\ \isavar{n}\ \isavar{i}{\isacharparenright}{\kern0pt}{\isacharparenright}{\kern0pt}\ {\isacharparenleft}{\kern0pt}\isaconst{pr{\isadigit{2}}fi}\ \isaconst{odWIdx}\ {\isadigit{0}}\ {\isacharparenleft}{\kern0pt}\isaconst{pr{\isadigit{2}}fi}\ \isaconst{seqWIdx}\ \isavar{n}\ \isavar{j}{\isacharparenright}{\kern0pt}{\isacharparenright}{\kern0pt}\ {\isacharequal}{\kern0pt}\ {\isadigit{0}}{\isacharparenright}{\kern0pt}\ {\isacharequal}{\kern0pt}\ \isaconst{otw{\isacharunderscore}{\kern0pt}lt}\ {\isacharparenleft}{\kern0pt}\isaconst{b{\isadigit{8}}{\isadigit{7}}w{\isacharunderscore}{\kern0pt}seq}\ \isavar{n}\ \isavar{i}{\isacharparenright}{\kern0pt}\ {\isacharparenleft}{\kern0pt}\isaconst{b{\isadigit{8}}{\isadigit{7}}w{\isacharunderscore}{\kern0pt}seq}\ \isavar{n}\ \isavar{j}{\isacharparenright}{\kern0pt}}%
}%
\SNIP{SIGA-Paper-Statements:thm:b87cw-nodesc-iff-0}{%
\isakeywordONE{thm}\isamarkupfalse%
\ b{\isadigit{8}}{\isadigit{7}}cw{\isacharunderscore}{\kern0pt}nodesc{\isacharunderscore}{\kern0pt}iff%
\isanewline%
}%
\SNIP{SIGA-Paper-Statements:thm:b87cw-nodesc-iff-1}{%
\isa{{\isacharparenleft}{\kern0pt}\isaconst{pr{\isadigit{2}}fi}\ {\isacharparenleft}{\kern0pt}\isaconst{pjLtIdx}\ \isaconst{otqVIdx}\ \isaconst{otq{\isadigit{3}}Idx}{\isacharparenright}{\kern0pt}\ {\isacharparenleft}{\kern0pt}\isaconst{pr{\isadigit{2}}fi}\ \isaconst{odWIdx}\ {\isadigit{0}}\ {\isacharparenleft}{\kern0pt}\isaconst{pr{\isadigit{2}}fi}\ \isaconst{seqWIdx}\ \isavar{n}\ {\isacharparenleft}{\kern0pt}\isaconst{Suc}\ \isavar{j}{\isacharparenright}{\kern0pt}{\isacharparenright}{\kern0pt}{\isacharparenright}{\kern0pt}\ {\isacharparenleft}{\kern0pt}\isaconst{pr{\isadigit{2}}fi}\ \isaconst{odWIdx}\ {\isadigit{0}}\ {\isacharparenleft}{\kern0pt}\isaconst{pr{\isadigit{2}}fi}\ \isaconst{seqWIdx}\ \isavar{n}\ \isavar{j}{\isacharparenright}{\kern0pt}{\isacharparenright}{\kern0pt}\ {\isasymnoteq}\ {\isadigit{0}}{\isacharparenright}{\kern0pt}\ {\isacharequal}{\kern0pt}\ {\isacharparenleft}{\kern0pt}\isaconst{cpy}\ {\isacharparenleft}{\kern0pt}\isaconst{pr{\isadigit{2}}fi}\ \isaconst{seqWIdx}\ \isavar{n}\ \isavar{j}{\isacharparenright}{\kern0pt}\ {\isacharequal}{\kern0pt}\ {\isadigit{0}}{\isacharparenright}{\kern0pt}}%
}%
\SNIP{SIGA-Paper-Statements:thm:b87cw-bound-desc-0}{%
\isakeywordONE{thm}\isamarkupfalse%
\ b{\isadigit{8}}{\isadigit{7}}cw{\isacharunderscore}{\kern0pt}bound{\isacharunderscore}{\kern0pt}desc%
\isanewline%
}%
\SNIP{SIGA-Paper-Statements:thm:b87cw-bound-desc-1}{%
\isa{\isaconst{pr{\isadigit{2}}fi}\ {\isacharparenleft}{\kern0pt}\isaconst{pjLtIdx}\ \isaconst{otqVIdx}\ \isaconst{otq{\isadigit{3}}Idx}{\isacharparenright}{\kern0pt}\ {\isacharparenleft}{\kern0pt}\isaconst{pr{\isadigit{2}}fi}\ \isaconst{odWIdx}\ {\isadigit{0}}\ {\isacharparenleft}{\kern0pt}\isaconst{pr{\isadigit{2}}fi}\ \isaconst{seqWIdx}\ {\isacharparenleft}{\kern0pt}\isaconst{Suc}\ \isavar{n}{\isacharparenright}{\kern0pt}\ {\isacharparenleft}{\kern0pt}\isaconst{Suc}\ \isavar{m}{\isacharparenright}{\kern0pt}{\isacharparenright}{\kern0pt}{\isacharparenright}{\kern0pt}\ {\isacharparenleft}{\kern0pt}\isaconst{pr{\isadigit{2}}fi}\ \isaconst{odWIdx}\ {\isadigit{0}}\ {\isacharparenleft}{\kern0pt}\isaconst{pr{\isadigit{2}}fi}\ \isaconst{seqWIdx}\ {\isacharparenleft}{\kern0pt}\isaconst{Suc}\ \isavar{n}{\isacharparenright}{\kern0pt}\ \isavar{m}{\isacharparenright}{\kern0pt}{\isacharparenright}{\kern0pt}\ {\isasymnoteq}\ {\isadigit{0}}\ {\isasymLongrightarrow}\ \isaconst{b{\isadigit{8}}{\isadigit{7}}cw{\isacharunderscore}{\kern0pt}H}\ {\isacharparenleft}{\kern0pt}\isaconst{b{\isadigit{8}}{\isadigit{7}}cw{\isacharunderscore}{\kern0pt}c}\ \isavar{n}{\isacharparenright}{\kern0pt}\ {\isadigit{1}}\ {\isasymle}\ \isavar{m}\ {\isacharplus}{\kern0pt}\ {\isadigit{1}}}%
}%
\SNIP{SIGA-Paper-Statements:thm:b87cw-bound-desc-tight-0}{%
\isakeywordONE{thm}\isamarkupfalse%
\ b{\isadigit{8}}{\isadigit{7}}cw{\isacharunderscore}{\kern0pt}bound{\isacharunderscore}{\kern0pt}desc{\isacharunderscore}{\kern0pt}tight%
\isanewline%
}%
\SNIP{SIGA-Paper-Statements:thm:b87cw-bound-desc-tight-1}{%
\isa{{\isasymexists}\isabound{m}{\isachardot}{\kern0pt}\ \isaconst{pr{\isadigit{2}}fi}\ {\isacharparenleft}{\kern0pt}\isaconst{pjLtIdx}\ \isaconst{otqVIdx}\ \isaconst{otq{\isadigit{3}}Idx}{\isacharparenright}{\kern0pt}\ {\isacharparenleft}{\kern0pt}\isaconst{pr{\isadigit{2}}fi}\ \isaconst{odWIdx}\ {\isadigit{0}}\ {\isacharparenleft}{\kern0pt}\isaconst{pr{\isadigit{2}}fi}\ \isaconst{seqWIdx}\ {\isacharparenleft}{\kern0pt}\isaconst{Suc}\ \isavar{n}{\isacharparenright}{\kern0pt}\ {\isacharparenleft}{\kern0pt}\isaconst{Suc}\ \isabound{m}{\isacharparenright}{\kern0pt}{\isacharparenright}{\kern0pt}{\isacharparenright}{\kern0pt}\ {\isacharparenleft}{\kern0pt}\isaconst{pr{\isadigit{2}}fi}\ \isaconst{odWIdx}\ {\isadigit{0}}\ {\isacharparenleft}{\kern0pt}\isaconst{pr{\isadigit{2}}fi}\ \isaconst{seqWIdx}\ {\isacharparenleft}{\kern0pt}\isaconst{Suc}\ \isavar{n}{\isacharparenright}{\kern0pt}\ \isabound{m}{\isacharparenright}{\kern0pt}{\isacharparenright}{\kern0pt}\ {\isasymnoteq}\ {\isadigit{0}}\ {\isasymand}\ \isabound{m}\ {\isacharplus}{\kern0pt}\ {\isadigit{1}}\ {\isacharequal}{\kern0pt}\ \isaconst{b{\isadigit{8}}{\isadigit{7}}cw{\isacharunderscore}{\kern0pt}H}\ {\isacharparenleft}{\kern0pt}\isaconst{b{\isadigit{8}}{\isadigit{7}}cw{\isacharunderscore}{\kern0pt}c}\ \isavar{n}{\isacharparenright}{\kern0pt}\ {\isadigit{1}}}%
}%
\SNIP{SIGA-Paper-Statements:thm:b87cw-desc-live-0}{%
\isakeywordONE{thm}\isamarkupfalse%
\ b{\isadigit{8}}{\isadigit{7}}cw{\isacharunderscore}{\kern0pt}desc{\isacharunderscore}{\kern0pt}live%
\isanewline%
}%
\SNIP{SIGA-Paper-Statements:thm:b87cw-desc-live-1}{%
\isa{\isaconst{pr{\isadigit{2}}fi}\ {\isacharparenleft}{\kern0pt}\isaconst{pjLtIdx}\ \isaconst{otqVIdx}\ \isaconst{otq{\isadigit{3}}Idx}{\isacharparenright}{\kern0pt}\ {\isacharparenleft}{\kern0pt}\isaconst{pr{\isadigit{2}}fi}\ \isaconst{odWIdx}\ {\isadigit{0}}\ {\isacharparenleft}{\kern0pt}\isaconst{pr{\isadigit{2}}fi}\ \isaconst{seqWIdx}\ \isavar{n}\ {\isacharparenleft}{\kern0pt}\isaconst{Suc}\ {\isadigit{0}}{\isacharparenright}{\kern0pt}{\isacharparenright}{\kern0pt}{\isacharparenright}{\kern0pt}\ {\isacharparenleft}{\kern0pt}\isaconst{pr{\isadigit{2}}fi}\ \isaconst{odWIdx}\ {\isadigit{0}}\ {\isacharparenleft}{\kern0pt}\isaconst{pr{\isadigit{2}}fi}\ \isaconst{seqWIdx}\ \isavar{n}\ {\isadigit{0}}{\isacharparenright}{\kern0pt}{\isacharparenright}{\kern0pt}\ {\isacharequal}{\kern0pt}\ {\isadigit{0}}}%
}%
\SNIP{SIGA-Paper-Statements:thm:idw-Rq-def-0}{%
\isakeywordONE{thm}\isamarkupfalse%
\ idw{\isacharunderscore}{\kern0pt}Rq{\isacharunderscore}{\kern0pt}def%
\isanewline%
}%
\SNIP{SIGA-Paper-Statements:thm:idw-Rq-def-1}{%
\isa{\isaconst{idw{\isacharunderscore}{\kern0pt}Rq}\ \isavar{xs}\ {\isacharequal}{\kern0pt}\ {\isacharparenleft}{\kern0pt}\isaconst{pr{\isadigit{2}}fi}\ {\isacharparenleft}{\kern0pt}\isaconst{rga{\isachardot}{\kern0pt}pjLtIdx}\ \isaconst{rga{\isachardot}{\kern0pt}otqVIdx}\ \isaconst{rga{\isachardot}{\kern0pt}otq{\isadigit{3}}Idx}{\isacharparenright}{\kern0pt}\ {\isacharparenleft}{\kern0pt}\isavar{xs}\ {\isacharbang}{\kern0pt}\ {\isadigit{0}}{\isacharparenright}{\kern0pt}\ {\isacharparenleft}{\kern0pt}\isavar{xs}\ {\isacharbang}{\kern0pt}\ {\isadigit{1}}{\isacharparenright}{\kern0pt}\ {\isacharequal}{\kern0pt}\ {\isadigit{0}}{\isacharparenright}{\kern0pt}}%
}%
\SNIP{SIGA-Paper-Statements:thm:idw-Sq-def-0}{%
\isakeywordONE{thm}\isamarkupfalse%
\ idw{\isacharunderscore}{\kern0pt}Sq{\isacharunderscore}{\kern0pt}def%
\isanewline%
}%
\SNIP{SIGA-Paper-Statements:thm:idw-Sq-def-1}{%
\isa{\isaconst{idw{\isacharunderscore}{\kern0pt}Sq}\ {\isacharequal}{\kern0pt}\ \isaconst{prSub}\ \isaconst{rga{\isachardot}{\kern0pt}odWIdx}\ \isaconst{rga{\isachardot}{\kern0pt}zeroIdx}\ \isaconst{rga{\isachardot}{\kern0pt}seqWIdx}}%
}%
\SNIP{SIGA-Paper-Statements:thm:idw-DescW-def-0}{%
\isakeywordONE{thm}\isamarkupfalse%
\ idw{\isacharunderscore}{\kern0pt}DescW{\isacharunderscore}{\kern0pt}def%
\isanewline%
}%
\SNIP{SIGA-Paper-Statements:thm:idw-DescW-def-1}{%
\isa{\isaconst{idw{\isacharunderscore}{\kern0pt}DescW}\ {\isacharequal}{\kern0pt}\ \isaconst{idv{\isacharunderscore}{\kern0pt}Tsh}\ {\isacharparenleft}{\kern0pt}\isaconst{idv{\isacharunderscore}{\kern0pt}ND}\ \isaconst{idw{\isacharunderscore}{\kern0pt}Rq}\ \isaconst{idw{\isacharunderscore}{\kern0pt}Sq}{\isacharparenright}{\kern0pt}}%
}%
\SNIP{SIGA-Paper-Statements:thm:idw-Sq-val-0}{%
\isakeywordONE{thm}\isamarkupfalse%
\ idw{\isacharunderscore}{\kern0pt}Sq{\isacharunderscore}{\kern0pt}val%
\isanewline%
}%
\SNIP{SIGA-Paper-Statements:thm:idw-Sq-val-1}{%
\isa{\isaconst{pr{\isadigit{2}}fi}\ \isaconst{idw{\isacharunderscore}{\kern0pt}Sq}\ \isavar{n}\ \isavar{j}\ {\isacharequal}{\kern0pt}\ \isaconst{pr{\isadigit{2}}fi}\ \isaconst{rga{\isachardot}{\kern0pt}odWIdx}\ {\isadigit{0}}\ {\isacharparenleft}{\kern0pt}\isaconst{pr{\isadigit{2}}fi}\ \isaconst{rga{\isachardot}{\kern0pt}seqWIdx}\ \isavar{n}\ \isavar{j}{\isacharparenright}{\kern0pt}}%
}%
\SNIP{SIGA-Paper-Statements:thm:idw-Rq-sgq-0}{%
\isakeywordONE{thm}\isamarkupfalse%
\ idw{\isacharunderscore}{\kern0pt}Rq{\isacharunderscore}{\kern0pt}sgq%
\isanewline%
}%
\SNIP{SIGA-Paper-Statements:thm:idw-Rq-sgq-1}{%
\isa{\isaconst{idw{\isacharunderscore}{\kern0pt}Rq}\ {\isacharbrackleft}{\kern0pt}\isavar{y}{\isacharcomma}{\kern0pt}\ \isavar{x}{\isacharbrackright}{\kern0pt}\ {\isacharequal}{\kern0pt}\ \isaconst{rga{\isachardot}{\kern0pt}pk{\isacharunderscore}{\kern0pt}lt}\ {\isacharparenleft}{\kern0pt}\isaconst{rga{\isachardot}{\kern0pt}pjLtIdx}\ \isaconst{rga{\isachardot}{\kern0pt}otqVIdx}\ \isaconst{rga{\isachardot}{\kern0pt}otq{\isadigit{3}}Idx}{\isacharparenright}{\kern0pt}\ \isavar{y}\ \isavar{x}}%
}%
\SNIP{SIGA-Paper-Statements:thm:idw-ax-Q-0}{%
\isakeywordONE{thm}\isamarkupfalse%
\ idw{\isacharunderscore}{\kern0pt}ax{\isacharunderscore}{\kern0pt}Q%
\isanewline%
}%
\SNIP{SIGA-Paper-Statements:thm:idw-ax-Q-1}{%
\isa{\isaconst{idw{\isacharunderscore}{\kern0pt}ax}\ {\isacharparenleft}{\kern0pt}\isaconst{idv{\isacharunderscore}{\kern0pt}Q}\ \isavar{R}\ \isavar{S}{\isacharparenright}{\kern0pt}}%
}%
\SNIP{SIGA-Paper-Statements:thm:idw-thmW-0}{%
\isakeywordONE{thm}\isamarkupfalse%
\ idw{\isacharunderscore}{\kern0pt}thmW%
\isanewline%
}%
\SNIP{SIGA-Paper-Statements:thm:idw-thmW-1}{%
\isa{\isaconst{idw{\isacharunderscore}{\kern0pt}prv}\ {\isacharparenleft}{\kern0pt}\isaconst{idv{\isacharunderscore}{\kern0pt}TI}\ \isavar{R}\ {\isacharparenleft}{\kern0pt}\isaconst{idv{\isacharunderscore}{\kern0pt}F{\isadigit{0}}}\ \isavar{R}\ \isavar{S}{\isacharparenright}{\kern0pt}{\isacharparenright}{\kern0pt}\ {\isasymLongrightarrow}\ \isaconst{idw{\isacharunderscore}{\kern0pt}prv}\ {\isacharparenleft}{\kern0pt}\isaconst{idv{\isacharunderscore}{\kern0pt}NDS}\ \isavar{R}\ \isavar{S}{\isacharparenright}{\kern0pt}}%
}%
\SNIP{SIGA-Paper-Statements:thm:idw-ND-q-iff-0}{%
\isakeywordONE{thm}\isamarkupfalse%
\ idw{\isacharunderscore}{\kern0pt}ND{\isacharunderscore}{\kern0pt}q{\isacharunderscore}{\kern0pt}iff%
\isanewline%
}%
\SNIP{SIGA-Paper-Statements:thm:idw-ND-q-iff-1}{%
\isa{\isaconst{idv{\isacharunderscore}{\kern0pt}ND}\ \isaconst{idw{\isacharunderscore}{\kern0pt}Rq}\ \isaconst{idw{\isacharunderscore}{\kern0pt}Sq}\ {\isacharbrackleft}{\kern0pt}\isavar{n}{\isacharcomma}{\kern0pt}\ \isavar{j}{\isacharbrackright}{\kern0pt}\ {\isacharequal}{\kern0pt}\ \isaconst{idw{\isacharunderscore}{\kern0pt}RB{\isadigit{8}}{\isadigit{7}}W}\ {\isacharbrackleft}{\kern0pt}\isavar{n}{\isacharcomma}{\kern0pt}\ \isavar{j}{\isacharbrackright}{\kern0pt}}%
}%
\SNIP{SIGA-Paper-Statements:thm:idw-not-descW-0}{%
\isakeywordONE{thm}\isamarkupfalse%
\ idw{\isacharunderscore}{\kern0pt}not{\isacharunderscore}{\kern0pt}descW%
\isanewline%
}%
\SNIP{SIGA-Paper-Statements:thm:idw-not-descW-1}{%
\isa{{\isasymnot}\ \isaconst{idw{\isacharunderscore}{\kern0pt}prv}\ \isaconst{idw{\isacharunderscore}{\kern0pt}DescW}\ {\isasymand}\ {\isasymnot}\ \isaconst{idw{\isacharunderscore}{\kern0pt}prv}\ {\isacharparenleft}{\kern0pt}\isaconst{idv{\isacharunderscore}{\kern0pt}NDS}\ \isaconst{idw{\isacharunderscore}{\kern0pt}Rq}\ \isaconst{idw{\isacharunderscore}{\kern0pt}Sq}{\isacharparenright}{\kern0pt}}%
}%
\SNIP{SIGA-Paper-Statements:thm:idw-not-TI-q-0}{%
\isakeywordONE{thm}\isamarkupfalse%
\ idw{\isacharunderscore}{\kern0pt}not{\isacharunderscore}{\kern0pt}TI{\isacharunderscore}{\kern0pt}q%
\isanewline%
}%
\SNIP{SIGA-Paper-Statements:thm:idw-not-TI-q-1}{%
\isa{{\isasymnot}\ \isaconst{idw{\isacharunderscore}{\kern0pt}prv}\ {\isacharparenleft}{\kern0pt}\isaconst{idv{\isacharunderscore}{\kern0pt}TI}\ \isaconst{idw{\isacharunderscore}{\kern0pt}Rq}\ {\isacharparenleft}{\kern0pt}\isaconst{idv{\isacharunderscore}{\kern0pt}F{\isadigit{0}}}\ \isaconst{idw{\isacharunderscore}{\kern0pt}Rq}\ \isaconst{idw{\isacharunderscore}{\kern0pt}Sq}{\isacharparenright}{\kern0pt}{\isacharparenright}{\kern0pt}}%
}%
\SNIP{SIGA-Paper-Statements:thm:idw-not-descW-idu-0}{%
\isakeywordONE{thm}\isamarkupfalse%
\ idw{\isacharunderscore}{\kern0pt}not{\isacharunderscore}{\kern0pt}descW{\isacharunderscore}{\kern0pt}idu%
\isanewline%
}%
\SNIP{SIGA-Paper-Statements:thm:idw-not-descW-idu-1}{%
\isa{{\isasymnot}\ \isaconst{idu{\isacharunderscore}{\kern0pt}prv}\ \isaconst{idw{\isacharunderscore}{\kern0pt}DescW}\ {\isasymand}\ {\isasymnot}\ \isaconst{idu{\isacharunderscore}{\kern0pt}prv}\ {\isacharparenleft}{\kern0pt}\isaconst{idv{\isacharunderscore}{\kern0pt}NDS}\ \isaconst{idw{\isacharunderscore}{\kern0pt}Rq}\ \isaconst{idw{\isacharunderscore}{\kern0pt}Sq}{\isacharparenright}{\kern0pt}}%
}%
\SNIP{SIGA-Paper-Statements:thm:idw-not-TI-q-idu-0}{%
\isakeywordONE{thm}\isamarkupfalse%
\ idw{\isacharunderscore}{\kern0pt}not{\isacharunderscore}{\kern0pt}TI{\isacharunderscore}{\kern0pt}q{\isacharunderscore}{\kern0pt}idu%
\isanewline%
}%
\SNIP{SIGA-Paper-Statements:thm:idw-not-TI-q-idu-1}{%
\isa{{\isasymnot}\ \isaconst{idu{\isacharunderscore}{\kern0pt}prv}\ {\isacharparenleft}{\kern0pt}\isaconst{idv{\isacharunderscore}{\kern0pt}TI}\ \isaconst{idw{\isacharunderscore}{\kern0pt}Rq}\ {\isacharparenleft}{\kern0pt}\isaconst{idv{\isacharunderscore}{\kern0pt}F{\isadigit{0}}}\ \isaconst{idw{\isacharunderscore}{\kern0pt}Rq}\ \isaconst{idw{\isacharunderscore}{\kern0pt}Sq}{\isacharparenright}{\kern0pt}{\isacharparenright}{\kern0pt}}%
}%
\SNIP{SIGA-Paper-Statements:thm:idw-TI-q-sent-0}{%
\isakeywordONE{thm}\isamarkupfalse%
\ idw{\isacharunderscore}{\kern0pt}TI{\isacharunderscore}{\kern0pt}q{\isacharunderscore}{\kern0pt}sent%
\isanewline%
}%
\SNIP{SIGA-Paper-Statements:thm:idw-TI-q-sent-1}{%
\isa{\isaconst{idv{\isacharunderscore}{\kern0pt}cl}\ {\isadigit{0}}\ {\isacharparenleft}{\kern0pt}\isaconst{idv{\isacharunderscore}{\kern0pt}TI}\ \isaconst{idw{\isacharunderscore}{\kern0pt}Rq}\ {\isacharparenleft}{\kern0pt}\isaconst{idv{\isacharunderscore}{\kern0pt}F{\isadigit{0}}}\ \isaconst{idw{\isacharunderscore}{\kern0pt}Rq}\ \isaconst{idw{\isacharunderscore}{\kern0pt}Sq}{\isacharparenright}{\kern0pt}{\isacharparenright}{\kern0pt}\ {\isasymand}\ \isaconst{idv{\isacharunderscore}{\kern0pt}LID}\ {\isacharparenleft}{\kern0pt}\isaconst{idv{\isacharunderscore}{\kern0pt}TI}\ \isaconst{idw{\isacharunderscore}{\kern0pt}Rq}\ {\isacharparenleft}{\kern0pt}\isaconst{idv{\isacharunderscore}{\kern0pt}F{\isadigit{0}}}\ \isaconst{idw{\isacharunderscore}{\kern0pt}Rq}\ \isaconst{idw{\isacharunderscore}{\kern0pt}Sq}{\isacharparenright}{\kern0pt}{\isacharparenright}{\kern0pt}\isasep\isanewline
}%
\SNIP{SIGA-Paper-Statements:thm:idw-TI-q-sent-2}{%
\isaconst{idv{\isacharunderscore}{\kern0pt}cl}\ {\isadigit{0}}\ {\isacharparenleft}{\kern0pt}\isaconst{idv{\isacharunderscore}{\kern0pt}NDS}\ \isaconst{idw{\isacharunderscore}{\kern0pt}Rq}\ \isaconst{idw{\isacharunderscore}{\kern0pt}Sq}{\isacharparenright}{\kern0pt}\ {\isasymand}\ \isaconst{idv{\isacharunderscore}{\kern0pt}LID}\ {\isacharparenleft}{\kern0pt}\isaconst{idv{\isacharunderscore}{\kern0pt}NDS}\ \isaconst{idw{\isacharunderscore}{\kern0pt}Rq}\ \isaconst{idw{\isacharunderscore}{\kern0pt}Sq}{\isacharparenright}{\kern0pt}\isasep\isanewline
}%
\SNIP{SIGA-Paper-Statements:thm:idw-TI-q-sent-3}{%
\isaconst{idv{\isacharunderscore}{\kern0pt}cl}\ {\isadigit{0}}\ \isaconst{idw{\isacharunderscore}{\kern0pt}DescW}\ {\isasymand}\ \isaconst{idv{\isacharunderscore}{\kern0pt}LID}\ \isaconst{idw{\isacharunderscore}{\kern0pt}DescW}}%
}%
\SNIP{SIGA-Paper-Statements:thm:idw-TI-false-0}{%
\isakeywordONE{thm}\isamarkupfalse%
\ idw{\isacharunderscore}{\kern0pt}TI{\isacharunderscore}{\kern0pt}false%
\isanewline%
}%
\SNIP{SIGA-Paper-Statements:thm:idw-TI-false-1}{%
\isa{{\isasymlbrakk}\isaconst{idv{\isacharunderscore}{\kern0pt}cl}\ {\isadigit{1}}\ \isavar{F}{\isacharsemicolon}{\kern0pt}\ \isaconst{idv{\isacharunderscore}{\kern0pt}LID}\ \isavar{F}{\isasymrbrakk}\ {\isasymLongrightarrow}\ \isaconst{idw{\isacharunderscore}{\kern0pt}prv}\ {\isacharparenleft}{\kern0pt}\isaconst{idv{\isacharunderscore}{\kern0pt}TI}\ {\isacharparenleft}{\kern0pt}{\isasymlambda}{\isacharunderscore}{\kern0pt}{\isachardot}{\kern0pt}\ \isaconst{False}{\isacharparenright}{\kern0pt}\ \isavar{F}{\isacharparenright}{\kern0pt}}%
}%
\SNIP{SIGA-Paper-Statements:thm:idw-TI-ctrl-0}{%
\isakeywordONE{thm}\isamarkupfalse%
\ idw{\isacharunderscore}{\kern0pt}TI{\isacharunderscore}{\kern0pt}ctrl%
\isanewline%
}%
\SNIP{SIGA-Paper-Statements:thm:idw-TI-ctrl-1}{%
\isa{\isaconst{idw{\isacharunderscore}{\kern0pt}prv}\ {\isacharparenleft}{\kern0pt}\isaconst{idv{\isacharunderscore}{\kern0pt}TI}\ {\isacharparenleft}{\kern0pt}{\isasymlambda}{\isacharunderscore}{\kern0pt}{\isachardot}{\kern0pt}\ \isaconst{False}{\isacharparenright}{\kern0pt}\ {\isacharparenleft}{\kern0pt}\isaconst{idv{\isacharunderscore}{\kern0pt}F{\isadigit{0}}}\ {\isacharparenleft}{\kern0pt}{\isasymlambda}{\isacharunderscore}{\kern0pt}{\isachardot}{\kern0pt}\ \isaconst{False}{\isacharparenright}{\kern0pt}\ \isaconst{idw{\isacharunderscore}{\kern0pt}Sq}{\isacharparenright}{\kern0pt}{\isacharparenright}{\kern0pt}}%
}%
\SNIP{SIGA-Paper-Statements:thm:idw-NDS-ctrl-0}{%
\isakeywordONE{thm}\isamarkupfalse%
\ idw{\isacharunderscore}{\kern0pt}NDS{\isacharunderscore}{\kern0pt}ctrl%
\isanewline%
}%
\SNIP{SIGA-Paper-Statements:thm:idw-NDS-ctrl-1}{%
\isa{\isaconst{idw{\isacharunderscore}{\kern0pt}prv}\ {\isacharparenleft}{\kern0pt}\isaconst{idv{\isacharunderscore}{\kern0pt}NDS}\ {\isacharparenleft}{\kern0pt}{\isasymlambda}{\isacharunderscore}{\kern0pt}{\isachardot}{\kern0pt}\ \isaconst{False}{\isacharparenright}{\kern0pt}\ \isaconst{idw{\isacharunderscore}{\kern0pt}Sq}{\isacharparenright}{\kern0pt}}%
}%
\SNIP{SIGA-Paper-Statements:context:rga+65-0}{%
\isakeywordONE{context}\isamarkupfalse%
\ rga%
}%
\SNIP{SIGA-Paper-Statements:thm:sri-cnfP-def-0}{%
\isakeywordONE{thm}\isamarkupfalse%
\ sri{\isacharunderscore}{\kern0pt}cnfP{\isacharunderscore}{\kern0pt}def%
\isanewline%
}%
\SNIP{SIGA-Paper-Statements:thm:sri-cnfP-def-1}{%
\isa{\isaconst{sri{\isacharunderscore}{\kern0pt}cnfP}\ \isavar{x}\ {\isacharequal}{\kern0pt}\ {\isacharparenleft}{\kern0pt}if\ \isaconst{pr{\isadigit{2}}fi}\ \isaconst{isCNFIdx}\ {\isadigit{0}}\ \isavar{x}\ {\isasymnoteq}\ {\isadigit{0}}\ then\ \isavar{x}\ else\ {\isadigit{0}}{\isacharparenright}{\kern0pt}}%
}%
\SNIP{SIGA-Paper-Statements:thm:sri-cnf-lt-def-0}{%
\isakeywordONE{thm}\isamarkupfalse%
\ sri{\isacharunderscore}{\kern0pt}cnf{\isacharunderscore}{\kern0pt}lt{\isacharunderscore}{\kern0pt}def%
\isanewline%
}%
\SNIP{SIGA-Paper-Statements:thm:sri-cnf-lt-def-1}{%
\isa{\isaconst{sri{\isacharunderscore}{\kern0pt}cnf{\isacharunderscore}{\kern0pt}lt}\ \isavar{a}\ \isavar{b}\ {\isacharequal}{\kern0pt}\ {\isacharparenleft}{\kern0pt}\isaconst{pr{\isadigit{2}}fi}\ \isaconst{ltCIdx}\ {\isacharparenleft}{\kern0pt}\isaconst{sri{\isacharunderscore}{\kern0pt}cnfP}\ \isavar{a}{\isacharparenright}{\kern0pt}\ {\isacharparenleft}{\kern0pt}\isaconst{sri{\isacharunderscore}{\kern0pt}cnfP}\ \isavar{b}{\isacharparenright}{\kern0pt}\ {\isacharequal}{\kern0pt}\ {\isadigit{0}}{\isacharparenright}{\kern0pt}}%
}%
\SNIP{SIGA-Paper-Statements:thm:sri-cnfR-def-0}{%
\isakeywordONE{thm}\isamarkupfalse%
\ sri{\isacharunderscore}{\kern0pt}cnfR{\isacharunderscore}{\kern0pt}def%
\isanewline%
}%
\SNIP{SIGA-Paper-Statements:thm:sri-cnfR-def-1}{%
\isa{\isaconst{sri{\isacharunderscore}{\kern0pt}cnfR}\ {\isasymequiv}\ \isactrlbold {\isasymlambda}{\isacharparenleft}{\kern0pt}\isactrlbold {\isasymlambda}\isaconst{sri{\isacharunderscore}{\kern0pt}cnfB}\ {\isacharparenleft}{\kern0pt}\isaconst{trmVar}\ {\isadigit{1}}{\isacharparenright}{\kern0pt}\ \isactrlbold v\isactrlsub {\isadigit{0}}{\isacharparenright}{\kern0pt}}%
}%
\SNIP{SIGA-Paper-Statements:thm:lvgB-def-0}{%
\isakeywordONE{thm}\isamarkupfalse%
\ lvgB{\isacharunderscore}{\kern0pt}def%
\isanewline%
}%
\SNIP{SIGA-Paper-Statements:thm:lvgB-def-1}{%
\isa{\isaconst{lvgB}\ \isavar{Rv}\ \isavar{a}\ \isavar{k}\ \isavar{ts}\ {\isasymequiv}\ if\ \isavar{k}\ {\isasymin}\ {\isacharbraceleft}{\kern0pt}{\isadigit{1}}{\isadigit{0}}{\isacharcomma}{\kern0pt}\ {\isadigit{1}}{\isadigit{1}}{\isacharbraceright}{\kern0pt}\ then\ {\isacharbrackleft}{\kern0pt}\isavar{Rv}\ \isactrlbold {\isasymcdot}\ \isaconst{hd}\ \isavar{ts}\ \isactrlbold {\isasymcdot}\ {\isacharparenleft}{\kern0pt}\isactrlbold n\isavar{a}{\isacharparenright}{\kern0pt}{\isacharbrackright}{\kern0pt}\ else\ {\isacharbrackleft}{\kern0pt}{\isacharbrackright}{\kern0pt}}%
}%
\SNIP{SIGA-Paper-Statements:thm:lvgCon-def-0}{%
\isakeywordONE{thm}\isamarkupfalse%
\ lvgCon{\isacharunderscore}{\kern0pt}def%
\isanewline%
}%
\SNIP{SIGA-Paper-Statements:thm:lvgCon-def-1}{%
\isa{\isaconst{lvgCon}\ \isavar{Rv}\ \isavar{a}\ {\isasymequiv}\ \isactrlbold A\ \isactrlbold {\isasymcdot}\ {\isacharparenleft}{\kern0pt}\isactrlbold {\isasymlambda}{\isacharparenleft}{\kern0pt}\isactrlbold {\isasymnot}\isaconst{iChkD}\ {\isacharparenleft}{\kern0pt}\isaconst{drvChkIdxG}\ {\isacharparenleft}{\kern0pt}\isaconst{lvgL}\ \isavar{Rv}\ \isavar{a}{\isacharparenright}{\kern0pt}{\isacharparenright}{\kern0pt}\ \isactrlbold v\isactrlsub {\isadigit{0}}\ \isaconst{cEq{\isadigit{0}}{\isadigit{1}}}{\isacharparenright}{\kern0pt}{\isacharparenright}{\kern0pt}}%
}%
\SNIP{SIGA-Paper-Statements:thm:lvgAccLaw-def-0}{%
\isakeywordONE{thm}\isamarkupfalse%
\ lvgAccLaw{\isacharunderscore}{\kern0pt}def%
\isanewline%
}%
\SNIP{SIGA-Paper-Statements:thm:lvgAccLaw-def-1}{%
\isa{\isaconst{lvgAccLaw}\ \isavar{Rv}\ {\isasymequiv}\ {\isasymforall}\isabound{slt}\ \isabound{sR}\ \isabound{E}\ \isabound{ar}\ \isabound{lv}\ \isabound{ante}\ \isabound{bnd}\ \isabound{{\isasymGamma}}\ \isabound{z}{\isachardot}{\kern0pt}\ \isaconst{sri{\isacharunderscore}{\kern0pt}tab}\ \isabound{slt}\ \isabound{sR}\ \isabound{E}\ \isabound{ar}\ \isabound{lv}\ \isabound{ante}\ {\isasymlongrightarrow}\ \isaconst{wfcW}\ {\isacharparenleft}{\kern0pt}\isaconst{wftx}\ \isabound{E}{\isacharparenright}{\kern0pt}\ \isabound{{\isasymGamma}}\ {\isasymlongrightarrow}\ \isaconst{prf{\isacharunderscore}{\kern0pt}derives{\isachardot}{\kern0pt}entails}\ {\isacharparenleft}{\kern0pt}\isaconst{sri{\isacharunderscore}{\kern0pt}host{\isachardot}{\kern0pt}sri{\isacharunderscore}{\kern0pt}derives}\ \isabound{E}\ \isabound{ar}\ \isabound{ante}\ {\isacharparenleft}{\kern0pt}\isaconst{sri{\isacharunderscore}{\kern0pt}tab{\isachardot}{\kern0pt}sgf{\isacharunderscore}{\kern0pt}gfix}\ \isabound{E}\ \isabound{ar}{\isacharparenright}{\kern0pt}\ \isabound{bnd}{\isacharparenright}{\kern0pt}\ \isabound{{\isasymGamma}}\ {\isacharparenleft}{\kern0pt}\isabound{z}\ \isactrlbold N{\isacharparenright}{\kern0pt}\ {\isasymlongrightarrow}\ \isaconst{wft}\ \isabound{z}\ {\isasymlongrightarrow}\ \isaconst{prf{\isacharunderscore}{\kern0pt}derives{\isachardot}{\kern0pt}entails}\ {\isacharparenleft}{\kern0pt}\isaconst{sri{\isacharunderscore}{\kern0pt}host{\isachardot}{\kern0pt}sri{\isacharunderscore}{\kern0pt}derives}\ \isabound{E}\ \isabound{ar}\ \isabound{ante}\ {\isacharparenleft}{\kern0pt}\isaconst{sri{\isacharunderscore}{\kern0pt}tab{\isachardot}{\kern0pt}sgf{\isacharunderscore}{\kern0pt}gfix}\ \isabound{E}\ \isabound{ar}{\isacharparenright}{\kern0pt}\ \isabound{bnd}{\isacharparenright}{\kern0pt}\ \isabound{{\isasymGamma}}\ {\isacharparenleft}{\kern0pt}\isaconst{sri{\isacharunderscore}{\kern0pt}acc}\ \isavar{Rv}\ \isactrlbold {\isasymcdot}\ \isabound{z}{\isacharparenright}{\kern0pt}}%
}%
\SNIP{SIGA-Paper-Statements:thm:lvgOK-def-0}{%
\isakeywordONE{thm}\isamarkupfalse%
\ lvgOK{\isacharunderscore}{\kern0pt}def%
\isanewline%
}%
\SNIP{SIGA-Paper-Statements:thm:lvgOK-def-1}{%
\isa{\isaconst{lvgOK}\ \isavar{Rv}\ \isavar{bd}\ \isavar{a}\ {\isasymequiv}\ {\isasymforall}\isabound{{\isasymDelta}}\ \isabound{k}\ \isabound{u}\ \isabound{vs}{\isachardot}{\kern0pt}\ \isabound{k}\ {\isasymin}\ {\isacharbraceleft}{\kern0pt}{\isadigit{1}}{\isadigit{0}}{\isacharcomma}{\kern0pt}\ {\isadigit{1}}{\isadigit{1}}{\isacharbraceright}{\kern0pt}\ {\isasymlongrightarrow}\ \isaconst{prf{\isacharunderscore}{\kern0pt}derives{\isachardot}{\kern0pt}entails}\ {\isacharparenleft}{\kern0pt}\isaconst{sri{\isacharunderscore}{\kern0pt}host{\isachardot}{\kern0pt}sri{\isacharunderscore}{\kern0pt}derives}\ {\isacharbraceleft}{\kern0pt}{\isadigit{1}}{\isadigit{0}}{\isacharcomma}{\kern0pt}\ {\isadigit{1}}{\isadigit{1}}{\isacharbraceright}{\kern0pt}\ \isaconst{lvnAr}\ {\isacharparenleft}{\kern0pt}\isaconst{lvgAnte}\ \isavar{Rv}\ {\isacharparenleft}{\kern0pt}\isaconst{lvgKU}\ \isavar{Rv}{\isacharparenright}{\kern0pt}\ {\isacharparenleft}{\kern0pt}\isaconst{lvgKH}\ \isavar{Rv}{\isacharparenright}{\kern0pt}{\isacharparenright}{\kern0pt}\ {\isacharparenleft}{\kern0pt}\isaconst{sri{\isacharunderscore}{\kern0pt}tab{\isachardot}{\kern0pt}sgf{\isacharunderscore}{\kern0pt}gfix}\ {\isacharbraceleft}{\kern0pt}{\isadigit{1}}{\isadigit{0}}{\isacharcomma}{\kern0pt}\ {\isadigit{1}}{\isadigit{1}}{\isacharbraceright}{\kern0pt}\ \isaconst{lvnAr}{\isacharparenright}{\kern0pt}\ \isavar{bd}{\isacharparenright}{\kern0pt}\ \isabound{{\isasymDelta}}\ {\isacharparenleft}{\kern0pt}\isabound{u}\ \isactrlbold N{\isacharparenright}{\kern0pt}\ {\isasymlongrightarrow}\ \isaconst{prf{\isacharunderscore}{\kern0pt}derives{\isachardot}{\kern0pt}entails}\ {\isacharparenleft}{\kern0pt}\isaconst{sri{\isacharunderscore}{\kern0pt}host{\isachardot}{\kern0pt}sri{\isacharunderscore}{\kern0pt}derives}\ {\isacharbraceleft}{\kern0pt}{\isadigit{1}}{\isadigit{0}}{\isacharcomma}{\kern0pt}\ {\isadigit{1}}{\isadigit{1}}{\isacharbraceright}{\kern0pt}\ \isaconst{lvnAr}\ {\isacharparenleft}{\kern0pt}\isaconst{lvgAnte}\ \isavar{Rv}\ {\isacharparenleft}{\kern0pt}\isaconst{lvgKU}\ \isavar{Rv}{\isacharparenright}{\kern0pt}\ {\isacharparenleft}{\kern0pt}\isaconst{lvgKH}\ \isavar{Rv}{\isacharparenright}{\kern0pt}{\isacharparenright}{\kern0pt}\ {\isacharparenleft}{\kern0pt}\isaconst{sri{\isacharunderscore}{\kern0pt}tab{\isachardot}{\kern0pt}sgf{\isacharunderscore}{\kern0pt}gfix}\ {\isacharbraceleft}{\kern0pt}{\isadigit{1}}{\isadigit{0}}{\isacharcomma}{\kern0pt}\ {\isadigit{1}}{\isadigit{1}}{\isacharbraceright}{\kern0pt}\ \isaconst{lvnAr}{\isacharparenright}{\kern0pt}\ \isavar{bd}{\isacharparenright}{\kern0pt}\ \isabound{{\isasymDelta}}\ {\isacharparenleft}{\kern0pt}\isavar{Rv}\ \isactrlbold {\isasymcdot}\ \isabound{u}\ \isactrlbold {\isasymcdot}\ {\isacharparenleft}{\kern0pt}\isactrlbold n\isavar{a}{\isacharparenright}{\kern0pt}{\isacharparenright}{\kern0pt}\ {\isasymlongrightarrow}\ {\isacharparenleft}{\kern0pt}{\isasymforall}\isabound{{\isasymphi}}{\isasymin}\isaconst{set}\ {\isacharparenleft}{\kern0pt}\isavar{bd}\ \isabound{k}\ {\isacharparenleft}{\kern0pt}\isabound{u}\ {\isacharhash}{\kern0pt}\ \isabound{vs}{\isacharparenright}{\kern0pt}{\isacharparenright}{\kern0pt}{\isachardot}{\kern0pt}\ \isaconst{prf{\isacharunderscore}{\kern0pt}derives{\isachardot}{\kern0pt}entails}\ {\isacharparenleft}{\kern0pt}\isaconst{sri{\isacharunderscore}{\kern0pt}host{\isachardot}{\kern0pt}sri{\isacharunderscore}{\kern0pt}derives}\ {\isacharbraceleft}{\kern0pt}{\isadigit{1}}{\isadigit{0}}{\isacharcomma}{\kern0pt}\ {\isadigit{1}}{\isadigit{1}}{\isacharbraceright}{\kern0pt}\ \isaconst{lvnAr}\ {\isacharparenleft}{\kern0pt}\isaconst{lvgAnte}\ \isavar{Rv}\ {\isacharparenleft}{\kern0pt}\isaconst{lvgKU}\ \isavar{Rv}{\isacharparenright}{\kern0pt}\ {\isacharparenleft}{\kern0pt}\isaconst{lvgKH}\ \isavar{Rv}{\isacharparenright}{\kern0pt}{\isacharparenright}{\kern0pt}\ {\isacharparenleft}{\kern0pt}\isaconst{sri{\isacharunderscore}{\kern0pt}tab{\isachardot}{\kern0pt}sgf{\isacharunderscore}{\kern0pt}gfix}\ {\isacharbraceleft}{\kern0pt}{\isadigit{1}}{\isadigit{0}}{\isacharcomma}{\kern0pt}\ {\isadigit{1}}{\isadigit{1}}{\isacharbraceright}{\kern0pt}\ \isaconst{lvnAr}{\isacharparenright}{\kern0pt}\ \isavar{bd}{\isacharparenright}{\kern0pt}\ \isabound{{\isasymDelta}}\ \isabound{{\isasymphi}}{\isacharparenright}{\kern0pt}}%
}%
\SNIP{SIGA-Paper-Statements:thm:lvg0-def-0}{%
\isakeywordONE{thm}\isamarkupfalse%
\ lvg{\isadigit{0}}{\isacharunderscore}{\kern0pt}def%
\isanewline%
}%
\SNIP{SIGA-Paper-Statements:thm:lvg0-def-1}{%
\isa{\isaconst{lvg{\isadigit{0}}}\ \isavar{Rv}\ \isavar{Ltv}\ {\isasymequiv}\ {\isacharparenleft}{\kern0pt}\isaconst{Syntax{\isacharunderscore}{\kern0pt}Term{\isachardot}{\kern0pt}closed}\ \isavar{Rv}\ {\isasymand}\ \isaconst{gigc{\isachardot}{\kern0pt}wft}\ \isavar{Rv}\ {\isasymand}\ \isaconst{rga{\isachardot}{\kern0pt}kar{\isadigit{2}}}\ \isavar{Rv}{\isacharparenright}{\kern0pt}\ {\isasymand}\ {\isacharparenleft}{\kern0pt}{\isasymforall}\isabound{{\isasymGamma}}\ \isabound{w}\ \isabound{c}{\isachardot}{\kern0pt}\ \isaconst{prf{\isacharunderscore}{\kern0pt}derives{\isachardot}{\kern0pt}entails}\ \isaconst{rga{\isachardot}{\kern0pt}derives}\ \isabound{{\isasymGamma}}\ {\isacharparenleft}{\kern0pt}\isaconst{gigc{\isachardot}{\kern0pt}trmNat}\ \isabound{w}{\isacharparenright}{\kern0pt}\ {\isasymlongrightarrow}\ \isaconst{prf{\isacharunderscore}{\kern0pt}derives{\isachardot}{\kern0pt}entails}\ \isaconst{rga{\isachardot}{\kern0pt}derives}\ \isabound{{\isasymGamma}}\ {\isacharparenleft}{\kern0pt}\isaconst{gigc{\isachardot}{\kern0pt}trmApp}\ {\isacharparenleft}{\kern0pt}\isaconst{gigc{\isachardot}{\kern0pt}trmApp}\ \isavar{Rv}\ \isabound{w}{\isacharparenright}{\kern0pt}\ {\isacharparenleft}{\kern0pt}\isaconst{gigc{\isachardot}{\kern0pt}trm{\isacharunderscore}{\kern0pt}num}\ {\isadigit{0}}{\isacharparenright}{\kern0pt}{\isacharparenright}{\kern0pt}\ {\isasymlongrightarrow}\ \isaconst{gigc{\isachardot}{\kern0pt}wft}\ \isabound{c}\ {\isasymlongrightarrow}\ \isaconst{prf{\isacharunderscore}{\kern0pt}derives{\isachardot}{\kern0pt}entails}\ \isaconst{rga{\isachardot}{\kern0pt}derives}\ \isabound{{\isasymGamma}}\ \isabound{c}{\isacharparenright}{\kern0pt}\ {\isasymand}\ {\isacharparenleft}{\kern0pt}{\isasymforall}\isabound{{\isasymGamma}}\ \isabound{u}\ \isabound{y}\ \isabound{w}{\isachardot}{\kern0pt}\ \isaconst{prf{\isacharunderscore}{\kern0pt}derives{\isachardot}{\kern0pt}entails}\ \isaconst{rga{\isachardot}{\kern0pt}derives}\ \isabound{{\isasymGamma}}\ {\isacharparenleft}{\kern0pt}\isaconst{gigc{\isachardot}{\kern0pt}trmNat}\ \isabound{u}{\isacharparenright}{\kern0pt}\ {\isasymlongrightarrow}\ \isaconst{prf{\isacharunderscore}{\kern0pt}derives{\isachardot}{\kern0pt}entails}\ \isaconst{rga{\isachardot}{\kern0pt}derives}\ \isabound{{\isasymGamma}}\ {\isacharparenleft}{\kern0pt}\isaconst{gigc{\isachardot}{\kern0pt}trmNat}\ \isabound{y}{\isacharparenright}{\kern0pt}\ {\isasymlongrightarrow}\ \isaconst{prf{\isacharunderscore}{\kern0pt}derives{\isachardot}{\kern0pt}entails}\ \isaconst{rga{\isachardot}{\kern0pt}derives}\ \isabound{{\isasymGamma}}\ {\isacharparenleft}{\kern0pt}\isaconst{gigc{\isachardot}{\kern0pt}trmNat}\ \isabound{w}{\isacharparenright}{\kern0pt}\ {\isasymlongrightarrow}\ \isaconst{prf{\isacharunderscore}{\kern0pt}derives{\isachardot}{\kern0pt}entails}\ \isaconst{rga{\isachardot}{\kern0pt}derives}\ \isabound{{\isasymGamma}}\ {\isacharparenleft}{\kern0pt}\isaconst{gigc{\isachardot}{\kern0pt}trmApp}\ {\isacharparenleft}{\kern0pt}\isaconst{gigc{\isachardot}{\kern0pt}trmApp}\ \isavar{Rv}\ \isabound{u}{\isacharparenright}{\kern0pt}\ \isabound{y}{\isacharparenright}{\kern0pt}\ {\isasymlongrightarrow}\ \isaconst{prf{\isacharunderscore}{\kern0pt}derives{\isachardot}{\kern0pt}entails}\ \isaconst{rga{\isachardot}{\kern0pt}derives}\ \isabound{{\isasymGamma}}\ {\isacharparenleft}{\kern0pt}\isaconst{gigc{\isachardot}{\kern0pt}trmApp}\ {\isacharparenleft}{\kern0pt}\isaconst{gigc{\isachardot}{\kern0pt}trmApp}\ \isavar{Rv}\ \isabound{y}{\isacharparenright}{\kern0pt}\ \isabound{w}{\isacharparenright}{\kern0pt}\ {\isasymlongrightarrow}\ \isaconst{prf{\isacharunderscore}{\kern0pt}derives{\isachardot}{\kern0pt}entails}\ \isaconst{rga{\isachardot}{\kern0pt}derives}\ \isabound{{\isasymGamma}}\ {\isacharparenleft}{\kern0pt}\isaconst{gigc{\isachardot}{\kern0pt}trmApp}\ {\isacharparenleft}{\kern0pt}\isaconst{gigc{\isachardot}{\kern0pt}trmApp}\ \isavar{Rv}\ \isabound{u}{\isacharparenright}{\kern0pt}\ \isabound{w}{\isacharparenright}{\kern0pt}{\isacharparenright}{\kern0pt}\ {\isasymand}\ {\isacharparenleft}{\kern0pt}{\isasymforall}\isabound{i}\ \isabound{j}\ \isabound{{\isasymGamma}}{\isachardot}{\kern0pt}\ \isavar{Ltv}\ \isabound{i}\ \isabound{j}\ {\isasymlongrightarrow}\ \isaconst{prf{\isacharunderscore}{\kern0pt}derives{\isachardot}{\kern0pt}entails}\ \isaconst{rga{\isachardot}{\kern0pt}derives}\ \isabound{{\isasymGamma}}\ {\isacharparenleft}{\kern0pt}\isaconst{gigc{\isachardot}{\kern0pt}trmApp}\ {\isacharparenleft}{\kern0pt}\isaconst{gigc{\isachardot}{\kern0pt}trmApp}\ \isavar{Rv}\ {\isacharparenleft}{\kern0pt}\isaconst{gigc{\isachardot}{\kern0pt}trm{\isacharunderscore}{\kern0pt}num}\ \isabound{i}{\isacharparenright}{\kern0pt}{\isacharparenright}{\kern0pt}\ {\isacharparenleft}{\kern0pt}\isaconst{gigc{\isachardot}{\kern0pt}trm{\isacharunderscore}{\kern0pt}num}\ \isabound{j}{\isacharparenright}{\kern0pt}{\isacharparenright}{\kern0pt}{\isacharparenright}{\kern0pt}}%
}%
\SNIP{SIGA-Paper-Statements:thm:lvg-def-0}{%
\isakeywordONE{thm}\isamarkupfalse%
\ lvg{\isacharunderscore}{\kern0pt}def%
\isanewline%
}%
\SNIP{SIGA-Paper-Statements:thm:lvg-def-1}{%
\isa{\isaconst{lvg}\ \isavar{Rv}\ \isavar{Ltv}\ \isavar{Dv}\ {\isasymequiv}\ \isaconst{lvg{\isadigit{0}}}\ \isavar{Rv}\ \isavar{Ltv}\ {\isasymand}\ \isaconst{lvg{\isacharunderscore}{\kern0pt}axioms}\ \isavar{Rv}\ \isavar{Dv}}%
}%
\SNIP{SIGA-Paper-Statements:thm:lvg-axioms-def-0}{%
\isakeywordONE{thm}\isamarkupfalse%
\ lvg{\isacharunderscore}{\kern0pt}axioms{\isacharunderscore}{\kern0pt}def%
\isanewline%
}%
\SNIP{SIGA-Paper-Statements:thm:lvg-axioms-def-1}{%
\isa{\isaconst{lvg{\isacharunderscore}{\kern0pt}axioms}\ \isavar{Rv}\ \isavar{Dv}\ {\isasymequiv}\ {\isacharparenleft}{\kern0pt}{\isacharparenleft}{\kern0pt}{\isasymforall}\isabound{u}\ \isabound{w}{\isachardot}{\kern0pt}\ \isaconst{gigc{\isachardot}{\kern0pt}wft}\ \isabound{u}\ {\isasymlongrightarrow}\ \isaconst{gigc{\isachardot}{\kern0pt}wft}\ \isabound{w}\ {\isasymlongrightarrow}\ \isaconst{gigc{\isachardot}{\kern0pt}wft}\ {\isacharparenleft}{\kern0pt}\isavar{Dv}\ \isabound{u}\ \isabound{w}{\isacharparenright}{\kern0pt}{\isacharparenright}{\kern0pt}\ {\isasymand}\ {\isacharparenleft}{\kern0pt}{\isasymforall}\isabound{u}\ \isabound{w}\ \isabound{{\isasymGamma}}{\isachardot}{\kern0pt}\ \isaconst{gigc{\isachardot}{\kern0pt}wft}\ \isabound{u}\ {\isasymlongrightarrow}\ \isaconst{gigc{\isachardot}{\kern0pt}wft}\ \isabound{w}\ {\isasymlongrightarrow}\ \isaconst{prf{\isacharunderscore}{\kern0pt}derives{\isachardot}{\kern0pt}entails}\ \isaconst{rga{\isachardot}{\kern0pt}derives}\ \isabound{{\isasymGamma}}\ {\isacharparenleft}{\kern0pt}\isaconst{gigc{\isachardot}{\kern0pt}trmEq}\ {\isacharparenleft}{\kern0pt}\isavar{Dv}\ \isabound{u}\ \isabound{w}{\isacharparenright}{\kern0pt}\ \isaconst{gigc{\isachardot}{\kern0pt}trm{\isadigit{0}}}{\isacharparenright}{\kern0pt}\ {\isasymlongrightarrow}\ \isaconst{prf{\isacharunderscore}{\kern0pt}derives{\isachardot}{\kern0pt}entails}\ \isaconst{rga{\isachardot}{\kern0pt}derives}\ \isabound{{\isasymGamma}}\ {\isacharparenleft}{\kern0pt}\isaconst{gigc{\isachardot}{\kern0pt}trmApp}\ {\isacharparenleft}{\kern0pt}\isaconst{gigc{\isachardot}{\kern0pt}trmApp}\ \isavar{Rv}\ \isabound{u}{\isacharparenright}{\kern0pt}\ \isabound{w}{\isacharparenright}{\kern0pt}{\isacharparenright}{\kern0pt}{\isacharparenright}{\kern0pt}\ {\isasymand}\ {\isacharparenleft}{\kern0pt}{\isasymforall}\isabound{{\isasymGamma}}\ \isabound{u}\ \isabound{w}{\isachardot}{\kern0pt}\ \isaconst{prf{\isacharunderscore}{\kern0pt}derives{\isachardot}{\kern0pt}entails}\ \isaconst{rga{\isachardot}{\kern0pt}derives}\ \isabound{{\isasymGamma}}\ {\isacharparenleft}{\kern0pt}\isaconst{gigc{\isachardot}{\kern0pt}trmNat}\ \isabound{u}{\isacharparenright}{\kern0pt}\ {\isasymlongrightarrow}\ \isaconst{prf{\isacharunderscore}{\kern0pt}derives{\isachardot}{\kern0pt}entails}\ \isaconst{rga{\isachardot}{\kern0pt}derives}\ \isabound{{\isasymGamma}}\ {\isacharparenleft}{\kern0pt}\isaconst{gigc{\isachardot}{\kern0pt}trmNat}\ \isabound{w}{\isacharparenright}{\kern0pt}\ {\isasymlongrightarrow}\ \isaconst{prf{\isacharunderscore}{\kern0pt}derives{\isachardot}{\kern0pt}entails}\ \isaconst{rga{\isachardot}{\kern0pt}derives}\ \isabound{{\isasymGamma}}\ {\isacharparenleft}{\kern0pt}\isaconst{gigc{\isachardot}{\kern0pt}trmOr}\ {\isacharparenleft}{\kern0pt}\isaconst{gigc{\isachardot}{\kern0pt}trmEq}\ {\isacharparenleft}{\kern0pt}\isavar{Dv}\ \isabound{u}\ \isabound{w}{\isacharparenright}{\kern0pt}\ \isaconst{gigc{\isachardot}{\kern0pt}trm{\isadigit{0}}}{\isacharparenright}{\kern0pt}\ {\isacharparenleft}{\kern0pt}\isaconst{gigc{\isachardot}{\kern0pt}trmNeg}\ {\isacharparenleft}{\kern0pt}\isaconst{gigc{\isachardot}{\kern0pt}trmEq}\ {\isacharparenleft}{\kern0pt}\isavar{Dv}\ \isabound{u}\ \isabound{w}{\isacharparenright}{\kern0pt}\ \isaconst{gigc{\isachardot}{\kern0pt}trm{\isadigit{0}}}{\isacharparenright}{\kern0pt}{\isacharparenright}{\kern0pt}{\isacharparenright}{\kern0pt}{\isacharparenright}{\kern0pt}\ {\isasymand}\ {\isacharparenleft}{\kern0pt}{\isasymforall}\isabound{{\isasymGamma}}\ \isabound{u}\ \isabound{w}{\isachardot}{\kern0pt}\ \isaconst{prf{\isacharunderscore}{\kern0pt}derives{\isachardot}{\kern0pt}entails}\ \isaconst{rga{\isachardot}{\kern0pt}derives}\ \isabound{{\isasymGamma}}\ {\isacharparenleft}{\kern0pt}\isaconst{gigc{\isachardot}{\kern0pt}trmNat}\ \isabound{u}{\isacharparenright}{\kern0pt}\ {\isasymlongrightarrow}\ \isaconst{prf{\isacharunderscore}{\kern0pt}derives{\isachardot}{\kern0pt}entails}\ \isaconst{rga{\isachardot}{\kern0pt}derives}\ \isabound{{\isasymGamma}}\ {\isacharparenleft}{\kern0pt}\isaconst{gigc{\isachardot}{\kern0pt}trmNat}\ \isabound{w}{\isacharparenright}{\kern0pt}\ {\isasymlongrightarrow}\ \isaconst{prf{\isacharunderscore}{\kern0pt}derives{\isachardot}{\kern0pt}entails}\ \isaconst{rga{\isachardot}{\kern0pt}derives}\ \isabound{{\isasymGamma}}\ {\isacharparenleft}{\kern0pt}\isaconst{gigc{\isachardot}{\kern0pt}trmNeg}\ {\isacharparenleft}{\kern0pt}\isaconst{gigc{\isachardot}{\kern0pt}trmEq}\ {\isacharparenleft}{\kern0pt}\isavar{Dv}\ \isabound{u}\ \isabound{w}{\isacharparenright}{\kern0pt}\ \isaconst{gigc{\isachardot}{\kern0pt}trm{\isadigit{0}}}{\isacharparenright}{\kern0pt}{\isacharparenright}{\kern0pt}\ {\isasymlongrightarrow}\ \isaconst{prf{\isacharunderscore}{\kern0pt}derives{\isachardot}{\kern0pt}entails}\ \isaconst{rga{\isachardot}{\kern0pt}derives}\ \isabound{{\isasymGamma}}\ {\isacharparenleft}{\kern0pt}\isaconst{rga{\isachardot}{\kern0pt}trV}\ {\isacharparenleft}{\kern0pt}\isaconst{rga{\isachardot}{\kern0pt}lvgLit}\ \isavar{Rv}\ {\isacharparenleft}{\kern0pt}\isaconst{rga{\isachardot}{\kern0pt}trNumC}\ \isabound{u}{\isacharparenright}{\kern0pt}\ {\isacharparenleft}{\kern0pt}\isaconst{rga{\isachardot}{\kern0pt}trNumC}\ \isabound{w}{\isacharparenright}{\kern0pt}{\isacharparenright}{\kern0pt}\ \isaconst{gigc{\isachardot}{\kern0pt}trm{\isadigit{0}}}{\isacharparenright}{\kern0pt}{\isacharparenright}{\kern0pt}\ {\isasymand}\ {\isacharparenleft}{\kern0pt}{\isasymforall}\isabound{{\isasymGamma}}\ \isabound{u}\ \isabound{w}{\isachardot}{\kern0pt}\ \isaconst{prf{\isacharunderscore}{\kern0pt}derives{\isachardot}{\kern0pt}entails}\ \isaconst{rga{\isachardot}{\kern0pt}derives}\ \isabound{{\isasymGamma}}\ {\isacharparenleft}{\kern0pt}\isaconst{gigc{\isachardot}{\kern0pt}trmNat}\ \isabound{u}{\isacharparenright}{\kern0pt}\ {\isasymlongrightarrow}\ \isaconst{prf{\isacharunderscore}{\kern0pt}derives{\isachardot}{\kern0pt}entails}\ \isaconst{rga{\isachardot}{\kern0pt}derives}\ \isabound{{\isasymGamma}}\ {\isacharparenleft}{\kern0pt}\isaconst{gigc{\isachardot}{\kern0pt}trmNat}\ \isabound{w}{\isacharparenright}{\kern0pt}\ {\isasymlongrightarrow}\ \isaconst{prf{\isacharunderscore}{\kern0pt}derives{\isachardot}{\kern0pt}entails}\ \isaconst{rga{\isachardot}{\kern0pt}derives}\ \isabound{{\isasymGamma}}\ {\isacharparenleft}{\kern0pt}\isaconst{gigc{\isachardot}{\kern0pt}trmApp}\ {\isacharparenleft}{\kern0pt}\isaconst{gigc{\isachardot}{\kern0pt}trmApp}\ \isavar{Rv}\ \isabound{u}{\isacharparenright}{\kern0pt}\ \isabound{w}{\isacharparenright}{\kern0pt}\ {\isasymlongrightarrow}\ \isaconst{prf{\isacharunderscore}{\kern0pt}derives{\isachardot}{\kern0pt}entails}\ \isaconst{rga{\isachardot}{\kern0pt}derives}\ \isabound{{\isasymGamma}}\ {\isacharparenleft}{\kern0pt}\isaconst{rga{\isachardot}{\kern0pt}trV}\ {\isacharparenleft}{\kern0pt}\isaconst{rga{\isachardot}{\kern0pt}lvgLit}\ \isavar{Rv}\ {\isacharparenleft}{\kern0pt}\isaconst{rga{\isachardot}{\kern0pt}trNumC}\ \isabound{u}{\isacharparenright}{\kern0pt}\ {\isacharparenleft}{\kern0pt}\isaconst{rga{\isachardot}{\kern0pt}trNumC}\ \isabound{w}{\isacharparenright}{\kern0pt}{\isacharparenright}{\kern0pt}\ {\isacharparenleft}{\kern0pt}\isaconst{gigc{\isachardot}{\kern0pt}trm{\isacharunderscore}{\kern0pt}num}\ {\isacharparenleft}{\kern0pt}\isaconst{Suc}\ {\isadigit{0}}{\isacharparenright}{\kern0pt}{\isacharparenright}{\kern0pt}{\isacharparenright}{\kern0pt}{\isacharparenright}{\kern0pt}}%
}%
\SNIP{SIGA-Paper-Statements:thm:lvgb-def-0}{%
\isakeywordONE{thm}\isamarkupfalse%
\ lvgb{\isacharunderscore}{\kern0pt}def%
\isanewline%
}%
\SNIP{SIGA-Paper-Statements:thm:lvgb-def-1}{%
\isa{\isaconst{lvgb}\ \isavar{Rv}\ \isavar{Ltv}\ {\isasymequiv}\ \isaconst{lvg{\isadigit{0}}}\ \isavar{Rv}\ \isavar{Ltv}\ {\isasymand}\ \isaconst{lvgb{\isacharunderscore}{\kern0pt}axioms}\ \isavar{Rv}}%
}%
\SNIP{SIGA-Paper-Statements:thm:lvgb-axioms-def-0}{%
\isakeywordONE{thm}\isamarkupfalse%
\ lvgb{\isacharunderscore}{\kern0pt}axioms{\isacharunderscore}{\kern0pt}def%
\isanewline%
}%
\SNIP{SIGA-Paper-Statements:thm:lvgb-axioms-def-1}{%
\isa{\isaconst{lvgb{\isacharunderscore}{\kern0pt}axioms}\ \isavar{Rv}\ {\isasymequiv}\ {\isasymforall}\isabound{{\isasymGamma}}\ \isabound{u}\ \isabound{w}{\isachardot}{\kern0pt}\ \isaconst{prf{\isacharunderscore}{\kern0pt}derives{\isachardot}{\kern0pt}entails}\ \isaconst{rga{\isachardot}{\kern0pt}derives}\ \isabound{{\isasymGamma}}\ {\isacharparenleft}{\kern0pt}\isaconst{gigc{\isachardot}{\kern0pt}trmNat}\ \isabound{u}{\isacharparenright}{\kern0pt}\ {\isasymlongrightarrow}\ \isaconst{prf{\isacharunderscore}{\kern0pt}derives{\isachardot}{\kern0pt}entails}\ \isaconst{rga{\isachardot}{\kern0pt}derives}\ \isabound{{\isasymGamma}}\ {\isacharparenleft}{\kern0pt}\isaconst{gigc{\isachardot}{\kern0pt}trmNat}\ \isabound{w}{\isacharparenright}{\kern0pt}\ {\isasymlongrightarrow}\ \isaconst{prf{\isacharunderscore}{\kern0pt}derives{\isachardot}{\kern0pt}entails}\ \isaconst{rga{\isachardot}{\kern0pt}derives}\ \isabound{{\isasymGamma}}\ {\isacharparenleft}{\kern0pt}\isaconst{gigc{\isachardot}{\kern0pt}trmTypeBool}\ {\isacharparenleft}{\kern0pt}\isaconst{gigc{\isachardot}{\kern0pt}trmApp}\ {\isacharparenleft}{\kern0pt}\isaconst{gigc{\isachardot}{\kern0pt}trmApp}\ \isavar{Rv}\ \isabound{u}{\isacharparenright}{\kern0pt}\ \isabound{w}{\isacharparenright}{\kern0pt}{\isacharparenright}{\kern0pt}}%
}%
\SNIP{SIGA-Paper-Statements:context:rga+66-0}{%
\isakeywordONE{context}\isamarkupfalse%
\ rga%
}%
\SNIP{SIGA-Paper-Statements:thm:lcd-lvg0-0}{%
\isakeywordONE{thm}\isamarkupfalse%
\ lcd{\isacharunderscore}{\kern0pt}lvg{\isadigit{0}}%
\isanewline%
}%
\SNIP{SIGA-Paper-Statements:thm:lcd-lvg0-1}{%
\isa{\isaconst{lvg{\isadigit{0}}}\ \isaconst{sri{\isacharunderscore}{\kern0pt}cnfR}\ \isaconst{sri{\isacharunderscore}{\kern0pt}cnf{\isacharunderscore}{\kern0pt}lt}}%
}%
\SNIP{SIGA-Paper-Statements:thm:lcd-lvg-0}{%
\isakeywordONE{thm}\isamarkupfalse%
\ lcd{\isacharunderscore}{\kern0pt}lvg%
\isanewline%
}%
\SNIP{SIGA-Paper-Statements:thm:lcd-lvg-1}{%
\isa{\isaconst{lvg}\ \isaconst{sri{\isacharunderscore}{\kern0pt}cnfR}\ \isaconst{sri{\isacharunderscore}{\kern0pt}cnf{\isacharunderscore}{\kern0pt}lt}\ {\isacharparenleft}{\kern0pt}{\isasymlambda}\isabound{u}{\isachardot}{\kern0pt}\ {\isacharparenleft}{\kern0pt}\isactrlbold {\isasymcdot}{\isacharparenright}{\kern0pt}\ {\isacharparenleft}{\kern0pt}\isaconst{cmp}\ {\isacharparenleft}{\kern0pt}\isaconst{pjLtIdx}\ \isaconst{isCNFIdx}\ \isaconst{ltCIdx}{\isacharparenright}{\kern0pt}\ \isactrlbold {\isasymcdot}\ \isabound{u}{\isacharparenright}{\kern0pt}{\isacharparenright}{\kern0pt}}%
}%
\SNIP{SIGA-Paper-Statements:thm:lcd-lvgb-0}{%
\isakeywordONE{thm}\isamarkupfalse%
\ lcd{\isacharunderscore}{\kern0pt}lvgb%
\isanewline%
}%
\SNIP{SIGA-Paper-Statements:thm:lcd-lvgb-1}{%
\isa{\isaconst{lvgb}\ \isaconst{sri{\isacharunderscore}{\kern0pt}cnfR}\ \isaconst{sri{\isacharunderscore}{\kern0pt}cnf{\isacharunderscore}{\kern0pt}lt}}%
}%
\SNIP{SIGA-Paper-Statements:thm:lcd-accLaw-0}{%
\isakeywordONE{thm}\isamarkupfalse%
\ lcd{\isacharunderscore}{\kern0pt}accLaw%
\isanewline%
}%
\SNIP{SIGA-Paper-Statements:thm:lcd-accLaw-1}{%
\isa{\isaconst{lvgAccLaw}\ \isaconst{sri{\isacharunderscore}{\kern0pt}cnfR}}%
}%
\SNIP{SIGA-Paper-Statements:context:sgf-host+11-0}{%
\isakeywordONE{context}\isamarkupfalse%
\ sgf{\isacharunderscore}{\kern0pt}host%
}%
\SNIP{SIGA-Paper-Statements:thm:sgc-acc-cnf-0}{%
\isakeywordONE{thm}\isamarkupfalse%
\ sgc{\isacharunderscore}{\kern0pt}acc{\isacharunderscore}{\kern0pt}cnf%
\isanewline%
}%
\SNIP{SIGA-Paper-Statements:thm:sgc-acc-cnf-1}{%
\isa{{\isasymlbrakk}\isaconst{wfcW}\ {\isacharparenleft}{\kern0pt}\isaconst{wftx}\ \isafree{E}{\isacharparenright}{\kern0pt}\ \isavar{{\isasymGamma}}{\isacharsemicolon}{\kern0pt}\ \isavar{{\isasymGamma}}\ {\isasymVdash}\ \isavar{b}\ \isactrlbold N{\isasymrbrakk}\ {\isasymLongrightarrow}\ \isavar{{\isasymGamma}}\ {\isasymVdash}\ \isaconst{trmAcc}\ \isaconst{sri{\isacharunderscore}{\kern0pt}cnfR}\ \isactrlbold {\isasymcdot}\ \isavar{b}}%
}%
\SNIP{SIGA-Paper-Statements:context:rga+67-0}{%
\isakeywordONE{context}\isamarkupfalse%
\ rga%
}%
\SNIP{SIGA-Paper-Statements:thm:lcx-cross-iff-0}{%
\isakeywordONE{thm}\isamarkupfalse%
\ lcx{\isacharunderscore}{\kern0pt}cross{\isacharunderscore}{\kern0pt}iff%
\isanewline%
}%
\SNIP{SIGA-Paper-Statements:thm:lcx-cross-iff-1}{%
\isa{\isaconst{prf{\isacharunderscore}{\kern0pt}derives{\isachardot}{\kern0pt}entails}\ {\isacharparenleft}{\kern0pt}\isaconst{sri{\isacharunderscore}{\kern0pt}host{\isachardot}{\kern0pt}sri{\isacharunderscore}{\kern0pt}derives}\ {\isacharbraceleft}{\kern0pt}{\isadigit{1}}{\isadigit{0}}{\isacharcomma}{\kern0pt}\ {\isadigit{1}}{\isadigit{1}}{\isacharbraceright}{\kern0pt}\ \isaconst{lvnAr}\ {\isacharparenleft}{\kern0pt}\isaconst{lvgAnte}\ \isaconst{sri{\isacharunderscore}{\kern0pt}cnfR}\ {\isacharparenleft}{\kern0pt}\isaconst{lvgKU}\ \isaconst{sri{\isacharunderscore}{\kern0pt}cnfR}{\isacharparenright}{\kern0pt}\ {\isacharparenleft}{\kern0pt}\isaconst{lvgKH}\ \isaconst{sri{\isacharunderscore}{\kern0pt}cnfR}{\isacharparenright}{\kern0pt}{\isacharparenright}{\kern0pt}\ {\isacharparenleft}{\kern0pt}\isaconst{sri{\isacharunderscore}{\kern0pt}tab{\isachardot}{\kern0pt}sgf{\isacharunderscore}{\kern0pt}gfix}\ {\isacharbraceleft}{\kern0pt}{\isadigit{1}}{\isadigit{0}}{\isacharcomma}{\kern0pt}\ {\isadigit{1}}{\isadigit{1}}{\isacharbraceright}{\kern0pt}\ \isaconst{lvnAr}{\isacharparenright}{\kern0pt}\ {\isacharparenleft}{\kern0pt}\isaconst{lvgB}\ \isaconst{sri{\isacharunderscore}{\kern0pt}cnfR}\ \isavar{b}{\isacharparenright}{\kern0pt}{\isacharparenright}{\kern0pt}\ {\isasymemptyset}\ {\isacharparenleft}{\kern0pt}\isaconst{lvgCon}\ \isaconst{sri{\isacharunderscore}{\kern0pt}cnfR}\ \isavar{a}{\isacharparenright}{\kern0pt}\ {\isacharequal}{\kern0pt}\ \isaconst{sri{\isacharunderscore}{\kern0pt}cnf{\isacharunderscore}{\kern0pt}lt}\ \isavar{a}\ \isavar{b}}%
}%
\SNIP{SIGA-Paper-Statements:thm:lcx-cnf-cross-0}{%
\isakeywordONE{thm}\isamarkupfalse%
\ lcx{\isacharunderscore}{\kern0pt}cnf{\isacharunderscore}{\kern0pt}cross%
\isanewline%
}%
\SNIP{SIGA-Paper-Statements:thm:lcx-cnf-cross-1}{%
\isa{\isaconst{sri{\isacharunderscore}{\kern0pt}cnf{\isacharunderscore}{\kern0pt}lt}\ \isavar{a}\ \isavar{c}\ {\isasymLongrightarrow}\ \isaconst{prf{\isacharunderscore}{\kern0pt}derives{\isachardot}{\kern0pt}entails}\ {\isacharparenleft}{\kern0pt}\isaconst{sri{\isacharunderscore}{\kern0pt}host{\isachardot}{\kern0pt}sri{\isacharunderscore}{\kern0pt}derives}\ {\isacharbraceleft}{\kern0pt}{\isadigit{1}}{\isadigit{0}}{\isacharcomma}{\kern0pt}\ {\isadigit{1}}{\isadigit{1}}{\isacharbraceright}{\kern0pt}\ \isaconst{lvnAr}\ {\isacharparenleft}{\kern0pt}\isaconst{lvgAnte}\ \isaconst{sri{\isacharunderscore}{\kern0pt}cnfR}\ {\isacharparenleft}{\kern0pt}\isaconst{lvgKU}\ \isaconst{sri{\isacharunderscore}{\kern0pt}cnfR}{\isacharparenright}{\kern0pt}\ {\isacharparenleft}{\kern0pt}\isaconst{lvgKH}\ \isaconst{sri{\isacharunderscore}{\kern0pt}cnfR}{\isacharparenright}{\kern0pt}{\isacharparenright}{\kern0pt}\ {\isacharparenleft}{\kern0pt}\isaconst{sri{\isacharunderscore}{\kern0pt}tab{\isachardot}{\kern0pt}sgf{\isacharunderscore}{\kern0pt}gfix}\ {\isacharbraceleft}{\kern0pt}{\isadigit{1}}{\isadigit{0}}{\isacharcomma}{\kern0pt}\ {\isadigit{1}}{\isadigit{1}}{\isacharbraceright}{\kern0pt}\ \isaconst{lvnAr}{\isacharparenright}{\kern0pt}\ {\isacharparenleft}{\kern0pt}\isaconst{lvgB}\ \isaconst{sri{\isacharunderscore}{\kern0pt}cnfR}\ \isavar{c}{\isacharparenright}{\kern0pt}{\isacharparenright}{\kern0pt}\ {\isasymemptyset}\ {\isacharparenleft}{\kern0pt}\isaconst{lvgCon}\ \isaconst{sri{\isacharunderscore}{\kern0pt}cnfR}\ \isavar{a}{\isacharparenright}{\kern0pt}}%
}%
\SNIP{SIGA-Paper-Statements:thm:lcx-cnf-cross-not-0}{%
\isakeywordONE{thm}\isamarkupfalse%
\ lcx{\isacharunderscore}{\kern0pt}cnf{\isacharunderscore}{\kern0pt}cross{\isacharunderscore}{\kern0pt}not%
\isanewline%
}%
\SNIP{SIGA-Paper-Statements:thm:lcx-cnf-cross-not-1}{%
\isa{{\isasymnot}\ \isaconst{sri{\isacharunderscore}{\kern0pt}cnf{\isacharunderscore}{\kern0pt}lt}\ \isavar{a}\ \isavar{b}\ {\isasymLongrightarrow}\ {\isasymnot}\ \isaconst{prf{\isacharunderscore}{\kern0pt}derives{\isachardot}{\kern0pt}entails}\ {\isacharparenleft}{\kern0pt}\isaconst{sri{\isacharunderscore}{\kern0pt}host{\isachardot}{\kern0pt}sri{\isacharunderscore}{\kern0pt}derives}\ {\isacharbraceleft}{\kern0pt}{\isadigit{1}}{\isadigit{0}}{\isacharcomma}{\kern0pt}\ {\isadigit{1}}{\isadigit{1}}{\isacharbraceright}{\kern0pt}\ \isaconst{lvnAr}\ {\isacharparenleft}{\kern0pt}\isaconst{lvgAnte}\ \isaconst{sri{\isacharunderscore}{\kern0pt}cnfR}\ {\isacharparenleft}{\kern0pt}\isaconst{lvgKU}\ \isaconst{sri{\isacharunderscore}{\kern0pt}cnfR}{\isacharparenright}{\kern0pt}\ {\isacharparenleft}{\kern0pt}\isaconst{lvgKH}\ \isaconst{sri{\isacharunderscore}{\kern0pt}cnfR}{\isacharparenright}{\kern0pt}{\isacharparenright}{\kern0pt}\ {\isacharparenleft}{\kern0pt}\isaconst{sri{\isacharunderscore}{\kern0pt}tab{\isachardot}{\kern0pt}sgf{\isacharunderscore}{\kern0pt}gfix}\ {\isacharbraceleft}{\kern0pt}{\isadigit{1}}{\isadigit{0}}{\isacharcomma}{\kern0pt}\ {\isadigit{1}}{\isadigit{1}}{\isacharbraceright}{\kern0pt}\ \isaconst{lvnAr}{\isacharparenright}{\kern0pt}\ {\isacharparenleft}{\kern0pt}\isaconst{lvgB}\ \isaconst{sri{\isacharunderscore}{\kern0pt}cnfR}\ \isavar{b}{\isacharparenright}{\kern0pt}{\isacharparenright}{\kern0pt}\ {\isasymemptyset}\ {\isacharparenleft}{\kern0pt}\isaconst{lvgCon}\ \isaconst{sri{\isacharunderscore}{\kern0pt}cnfR}\ \isavar{a}{\isacharparenright}{\kern0pt}}%
}%
\SNIP{SIGA-Paper-Statements:thm:lcx-cnf-NI-0}{%
\isakeywordONE{thm}\isamarkupfalse%
\ lcx{\isacharunderscore}{\kern0pt}cnf{\isacharunderscore}{\kern0pt}NI%
\isanewline%
}%
\SNIP{SIGA-Paper-Statements:thm:lcx-cnf-NI-1}{%
\isa{{\isasymlbrakk}{\isasymnot}\ \isaconst{sri{\isacharunderscore}{\kern0pt}cnf{\isacharunderscore}{\kern0pt}lt}\ \isavar{a}\ \isavar{b}{\isacharsemicolon}{\kern0pt}\ \isavar{{\isasymGamma}}\ {\isasymturnstile}\ \isavar{u}\ \isactrlbold N{\isacharsemicolon}{\kern0pt}\ \isavar{{\isasymGamma}}\ {\isasymturnstile}\ \isaconst{sri{\isacharunderscore}{\kern0pt}cnfR}\ \isactrlbold {\isasymcdot}\ \isavar{u}\ \isactrlbold {\isasymcdot}\ {\isacharparenleft}{\kern0pt}\isactrlbold n\isavar{b}{\isacharparenright}{\kern0pt}{\isasymrbrakk}\ {\isasymLongrightarrow}\ \isavar{{\isasymGamma}}\ {\isasymturnstile}\ \isaconst{sri{\isacharunderscore}{\kern0pt}cnfR}\ \isactrlbold {\isasymcdot}\ \isavar{u}\ \isactrlbold {\isasymcdot}\ {\isacharparenleft}{\kern0pt}\isactrlbold n\isavar{a}{\isacharparenright}{\kern0pt}}%
}%
\SNIP{SIGA-Paper-Statements:thm:lcd-Con0-0}{%
\isakeywordONE{thm}\isamarkupfalse%
\ lcd{\isacharunderscore}{\kern0pt}Con{\isadigit{0}}%
\isanewline%
}%
\SNIP{SIGA-Paper-Statements:thm:lcd-Con0-1}{%
\isa{\isaconst{prf{\isacharunderscore}{\kern0pt}derives{\isachardot}{\kern0pt}entails}\ {\isacharparenleft}{\kern0pt}\isaconst{sri{\isacharunderscore}{\kern0pt}host{\isachardot}{\kern0pt}sri{\isacharunderscore}{\kern0pt}derives}\ {\isacharbraceleft}{\kern0pt}{\isadigit{1}}{\isadigit{0}}{\isacharcomma}{\kern0pt}\ {\isadigit{1}}{\isadigit{1}}{\isacharbraceright}{\kern0pt}\ \isaconst{lvnAr}\ {\isacharparenleft}{\kern0pt}\isaconst{lvgAnte}\ \isaconst{sri{\isacharunderscore}{\kern0pt}cnfR}\ {\isacharparenleft}{\kern0pt}\isaconst{lvgKU}\ \isaconst{sri{\isacharunderscore}{\kern0pt}cnfR}{\isacharparenright}{\kern0pt}\ {\isacharparenleft}{\kern0pt}\isaconst{lvgKH}\ \isaconst{sri{\isacharunderscore}{\kern0pt}cnfR}{\isacharparenright}{\kern0pt}{\isacharparenright}{\kern0pt}\ {\isacharparenleft}{\kern0pt}\isaconst{sri{\isacharunderscore}{\kern0pt}tab{\isachardot}{\kern0pt}sgf{\isacharunderscore}{\kern0pt}gfix}\ {\isacharbraceleft}{\kern0pt}{\isadigit{1}}{\isadigit{0}}{\isacharcomma}{\kern0pt}\ {\isadigit{1}}{\isadigit{1}}{\isacharbraceright}{\kern0pt}\ \isaconst{lvnAr}{\isacharparenright}{\kern0pt}\ {\isacharparenleft}{\kern0pt}{\isasymlambda}{\isacharunderscore}{\kern0pt}\ {\isacharunderscore}{\kern0pt}{\isachardot}{\kern0pt}\ {\isacharbrackleft}{\kern0pt}{\isacharbrackright}{\kern0pt}{\isacharparenright}{\kern0pt}{\isacharparenright}{\kern0pt}\ {\isasymemptyset}\ {\isacharparenleft}{\kern0pt}\isaconst{lvgCon}\ \isaconst{sri{\isacharunderscore}{\kern0pt}cnfR}\ \isavar{a}{\isacharparenright}{\kern0pt}}%
}%
\SNIP{SIGA-Paper-Statements:thm:lcd-not-Con-0}{%
\isakeywordONE{thm}\isamarkupfalse%
\ lcd{\isacharunderscore}{\kern0pt}not{\isacharunderscore}{\kern0pt}Con%
\isanewline%
}%
\SNIP{SIGA-Paper-Statements:thm:lcd-not-Con-1}{%
\isa{{\isasymnot}\ \isaconst{prf{\isacharunderscore}{\kern0pt}derives{\isachardot}{\kern0pt}entails}\ {\isacharparenleft}{\kern0pt}\isaconst{sri{\isacharunderscore}{\kern0pt}host{\isachardot}{\kern0pt}sri{\isacharunderscore}{\kern0pt}derives}\ {\isacharbraceleft}{\kern0pt}{\isadigit{1}}{\isadigit{0}}{\isacharcomma}{\kern0pt}\ {\isadigit{1}}{\isadigit{1}}{\isacharbraceright}{\kern0pt}\ \isaconst{lvnAr}\ {\isacharparenleft}{\kern0pt}\isaconst{lvgAnte}\ \isaconst{sri{\isacharunderscore}{\kern0pt}cnfR}\ {\isacharparenleft}{\kern0pt}\isaconst{lvgKU}\ \isaconst{sri{\isacharunderscore}{\kern0pt}cnfR}{\isacharparenright}{\kern0pt}\ {\isacharparenleft}{\kern0pt}\isaconst{lvgKH}\ \isaconst{sri{\isacharunderscore}{\kern0pt}cnfR}{\isacharparenright}{\kern0pt}{\isacharparenright}{\kern0pt}\ {\isacharparenleft}{\kern0pt}\isaconst{sri{\isacharunderscore}{\kern0pt}tab{\isachardot}{\kern0pt}sgf{\isacharunderscore}{\kern0pt}gfix}\ {\isacharbraceleft}{\kern0pt}{\isadigit{1}}{\isadigit{0}}{\isacharcomma}{\kern0pt}\ {\isadigit{1}}{\isadigit{1}}{\isacharbraceright}{\kern0pt}\ \isaconst{lvnAr}{\isacharparenright}{\kern0pt}\ {\isacharparenleft}{\kern0pt}\isaconst{lvgB}\ \isaconst{sri{\isacharunderscore}{\kern0pt}cnfR}\ \isavar{a}{\isacharparenright}{\kern0pt}{\isacharparenright}{\kern0pt}\ {\isasymemptyset}\ {\isacharparenleft}{\kern0pt}\isaconst{lvgCon}\ \isaconst{sri{\isacharunderscore}{\kern0pt}cnfR}\ \isavar{a}{\isacharparenright}{\kern0pt}}%
}%
\SNIP{SIGA-Paper-Statements:thm:lcd-pair-0}{%
\isakeywordONE{thm}\isamarkupfalse%
\ lcd{\isacharunderscore}{\kern0pt}pair%
\isanewline%
}%
\SNIP{SIGA-Paper-Statements:thm:lcd-pair-1}{%
\isa{\isaconst{prf{\isacharunderscore}{\kern0pt}derives{\isachardot}{\kern0pt}entails}\ {\isacharparenleft}{\kern0pt}\isaconst{sri{\isacharunderscore}{\kern0pt}host{\isachardot}{\kern0pt}sri{\isacharunderscore}{\kern0pt}derives}\ {\isacharbraceleft}{\kern0pt}{\isadigit{1}}{\isadigit{0}}{\isacharcomma}{\kern0pt}\ {\isadigit{1}}{\isadigit{1}}{\isacharbraceright}{\kern0pt}\ \isaconst{lvnAr}\ {\isacharparenleft}{\kern0pt}\isaconst{lvgAnte}\ \isaconst{sri{\isacharunderscore}{\kern0pt}cnfR}\ {\isacharparenleft}{\kern0pt}\isaconst{lvgKU}\ \isaconst{sri{\isacharunderscore}{\kern0pt}cnfR}{\isacharparenright}{\kern0pt}\ {\isacharparenleft}{\kern0pt}\isaconst{lvgKH}\ \isaconst{sri{\isacharunderscore}{\kern0pt}cnfR}{\isacharparenright}{\kern0pt}{\isacharparenright}{\kern0pt}\ {\isacharparenleft}{\kern0pt}\isaconst{sri{\isacharunderscore}{\kern0pt}tab{\isachardot}{\kern0pt}sgf{\isacharunderscore}{\kern0pt}gfix}\ {\isacharbraceleft}{\kern0pt}{\isadigit{1}}{\isadigit{0}}{\isacharcomma}{\kern0pt}\ {\isadigit{1}}{\isadigit{1}}{\isacharbraceright}{\kern0pt}\ \isaconst{lvnAr}{\isacharparenright}{\kern0pt}\ {\isacharparenleft}{\kern0pt}{\isasymlambda}{\isacharunderscore}{\kern0pt}\ {\isacharunderscore}{\kern0pt}{\isachardot}{\kern0pt}\ {\isacharbrackleft}{\kern0pt}{\isacharbrackright}{\kern0pt}{\isacharparenright}{\kern0pt}{\isacharparenright}{\kern0pt}\ {\isasymemptyset}\ {\isacharparenleft}{\kern0pt}\isaconst{lvgCon}\ \isaconst{sri{\isacharunderscore}{\kern0pt}cnfR}\ \isavar{a}{\isacharparenright}{\kern0pt}\ {\isasymand}\ {\isasymnot}\ \isaconst{prf{\isacharunderscore}{\kern0pt}derives{\isachardot}{\kern0pt}entails}\ {\isacharparenleft}{\kern0pt}\isaconst{sri{\isacharunderscore}{\kern0pt}host{\isachardot}{\kern0pt}sri{\isacharunderscore}{\kern0pt}derives}\ {\isacharbraceleft}{\kern0pt}{\isadigit{1}}{\isadigit{0}}{\isacharcomma}{\kern0pt}\ {\isadigit{1}}{\isadigit{1}}{\isacharbraceright}{\kern0pt}\ \isaconst{lvnAr}\ {\isacharparenleft}{\kern0pt}\isaconst{lvgAnte}\ \isaconst{sri{\isacharunderscore}{\kern0pt}cnfR}\ {\isacharparenleft}{\kern0pt}\isaconst{lvgKU}\ \isaconst{sri{\isacharunderscore}{\kern0pt}cnfR}{\isacharparenright}{\kern0pt}\ {\isacharparenleft}{\kern0pt}\isaconst{lvgKH}\ \isaconst{sri{\isacharunderscore}{\kern0pt}cnfR}{\isacharparenright}{\kern0pt}{\isacharparenright}{\kern0pt}\ {\isacharparenleft}{\kern0pt}\isaconst{sri{\isacharunderscore}{\kern0pt}tab{\isachardot}{\kern0pt}sgf{\isacharunderscore}{\kern0pt}gfix}\ {\isacharbraceleft}{\kern0pt}{\isadigit{1}}{\isadigit{0}}{\isacharcomma}{\kern0pt}\ {\isadigit{1}}{\isadigit{1}}{\isacharbraceright}{\kern0pt}\ \isaconst{lvnAr}{\isacharparenright}{\kern0pt}\ {\isacharparenleft}{\kern0pt}\isaconst{lvgB}\ \isaconst{sri{\isacharunderscore}{\kern0pt}cnfR}\ \isavar{a}{\isacharparenright}{\kern0pt}{\isacharparenright}{\kern0pt}\ {\isasymemptyset}\ {\isacharparenleft}{\kern0pt}\isaconst{lvgCon}\ \isaconst{sri{\isacharunderscore}{\kern0pt}cnfR}\ \isavar{a}{\isacharparenright}{\kern0pt}}%
}%
\SNIP{SIGA-Paper-Statements:thm:lcd-faithful-0}{%
\isakeywordONE{thm}\isamarkupfalse%
\ lcd{\isacharunderscore}{\kern0pt}faithful%
\isanewline%
}%
\SNIP{SIGA-Paper-Statements:thm:lcd-faithful-1}{%
\isa{{\isacharparenleft}{\kern0pt}{\isasymemptyset}\ {\isasymturnstile}\ \isaconst{iChkD}\ {\isacharparenleft}{\kern0pt}\isaconst{drvChkIdxG}\ {\isacharparenleft}{\kern0pt}\isaconst{lvgL}\ \isaconst{sri{\isacharunderscore}{\kern0pt}cnfR}\ \isavar{a}{\isacharparenright}{\kern0pt}{\isacharparenright}{\kern0pt}\ {\isacharparenleft}{\kern0pt}\isactrlbold n{\isasymlbrace}\isavar{P}{\isasymrbrace}{\isacharparenright}{\kern0pt}\ {\isacharparenleft}{\kern0pt}\isactrlbold n{\isasymlbrace}\isavar{c}{\isasymrbrace}{\isacharparenright}{\kern0pt}{\isacharparenright}{\kern0pt}\ {\isacharequal}{\kern0pt}\ \isaconst{prf{\isacharunderscore}{\kern0pt}derives{\isachardot}{\kern0pt}proves}\ {\isacharparenleft}{\kern0pt}\isaconst{sri{\isacharunderscore}{\kern0pt}host{\isachardot}{\kern0pt}sri{\isacharunderscore}{\kern0pt}derives}\ {\isacharbraceleft}{\kern0pt}{\isadigit{1}}{\isadigit{0}}{\isacharcomma}{\kern0pt}\ {\isadigit{1}}{\isadigit{1}}{\isacharbraceright}{\kern0pt}\ \isaconst{lvnAr}\ {\isacharparenleft}{\kern0pt}\isaconst{lvgAnte}\ \isaconst{sri{\isacharunderscore}{\kern0pt}cnfR}\ {\isacharparenleft}{\kern0pt}\isaconst{lvgKU}\ \isaconst{sri{\isacharunderscore}{\kern0pt}cnfR}{\isacharparenright}{\kern0pt}\ {\isacharparenleft}{\kern0pt}\isaconst{lvgKH}\ \isaconst{sri{\isacharunderscore}{\kern0pt}cnfR}{\isacharparenright}{\kern0pt}{\isacharparenright}{\kern0pt}\ {\isacharparenleft}{\kern0pt}\isaconst{sri{\isacharunderscore}{\kern0pt}tab{\isachardot}{\kern0pt}sgf{\isacharunderscore}{\kern0pt}gfix}\ {\isacharbraceleft}{\kern0pt}{\isadigit{1}}{\isadigit{0}}{\isacharcomma}{\kern0pt}\ {\isadigit{1}}{\isadigit{1}}{\isacharbraceright}{\kern0pt}\ \isaconst{lvnAr}{\isacharparenright}{\kern0pt}\ {\isacharparenleft}{\kern0pt}\isaconst{lvgB}\ \isaconst{sri{\isacharunderscore}{\kern0pt}cnfR}\ \isavar{a}{\isacharparenright}{\kern0pt}{\isacharparenright}{\kern0pt}\ \isavar{P}\ {\isasymemptyset}\ \isavar{c}}%
}%
\SNIP{SIGA-Paper-Statements:thm:lcd-pair-faithful-0}{%
\isakeywordONE{thm}\isamarkupfalse%
\ lcd{\isacharunderscore}{\kern0pt}pair{\isacharunderscore}{\kern0pt}faithful%
\isanewline%
}%
\SNIP{SIGA-Paper-Statements:thm:lcd-pair-faithful-1}{%
\isa{{\isasymforall}\isabound{Chk}{\isachardot}{\kern0pt}\ \isabound{Chk}\ {\isacharequal}{\kern0pt}\ \isaconst{drvChkIdxG}\ {\isacharparenleft}{\kern0pt}\isaconst{lvgL}\ \isaconst{sri{\isacharunderscore}{\kern0pt}cnfR}\ \isavar{a}{\isacharparenright}{\kern0pt}\ {\isasymlongrightarrow}\ \isaconst{prf{\isacharunderscore}{\kern0pt}derives{\isachardot}{\kern0pt}entails}\ {\isacharparenleft}{\kern0pt}\isaconst{sri{\isacharunderscore}{\kern0pt}host{\isachardot}{\kern0pt}sri{\isacharunderscore}{\kern0pt}derives}\ {\isacharbraceleft}{\kern0pt}{\isadigit{1}}{\isadigit{0}}{\isacharcomma}{\kern0pt}\ {\isadigit{1}}{\isadigit{1}}{\isacharbraceright}{\kern0pt}\ \isaconst{lvnAr}\ {\isacharparenleft}{\kern0pt}\isaconst{lvgAnte}\ \isaconst{sri{\isacharunderscore}{\kern0pt}cnfR}\ {\isacharparenleft}{\kern0pt}\isaconst{lvgKU}\ \isaconst{sri{\isacharunderscore}{\kern0pt}cnfR}{\isacharparenright}{\kern0pt}\ {\isacharparenleft}{\kern0pt}\isaconst{lvgKH}\ \isaconst{sri{\isacharunderscore}{\kern0pt}cnfR}{\isacharparenright}{\kern0pt}{\isacharparenright}{\kern0pt}\ {\isacharparenleft}{\kern0pt}\isaconst{sri{\isacharunderscore}{\kern0pt}tab{\isachardot}{\kern0pt}sgf{\isacharunderscore}{\kern0pt}gfix}\ {\isacharbraceleft}{\kern0pt}{\isadigit{1}}{\isadigit{0}}{\isacharcomma}{\kern0pt}\ {\isadigit{1}}{\isadigit{1}}{\isacharbraceright}{\kern0pt}\ \isaconst{lvnAr}{\isacharparenright}{\kern0pt}\ {\isacharparenleft}{\kern0pt}{\isasymlambda}{\isacharunderscore}{\kern0pt}\ {\isacharunderscore}{\kern0pt}{\isachardot}{\kern0pt}\ {\isacharbrackleft}{\kern0pt}{\isacharbrackright}{\kern0pt}{\isacharparenright}{\kern0pt}{\isacharparenright}{\kern0pt}\ {\isasymemptyset}\ {\isacharparenleft}{\kern0pt}\isactrlbold A\ \isactrlbold {\isasymcdot}\ {\isacharparenleft}{\kern0pt}\isactrlbold {\isasymlambda}{\isacharparenleft}{\kern0pt}\isactrlbold {\isasymnot}\isaconst{iChkD}\ \isabound{Chk}\ \isactrlbold v\isactrlsub {\isadigit{0}}\ \isaconst{cEq{\isadigit{0}}{\isadigit{1}}}{\isacharparenright}{\kern0pt}{\isacharparenright}{\kern0pt}{\isacharparenright}{\kern0pt}\ {\isasymand}\ {\isasymnot}\ \isaconst{prf{\isacharunderscore}{\kern0pt}derives{\isachardot}{\kern0pt}entails}\ {\isacharparenleft}{\kern0pt}\isaconst{sri{\isacharunderscore}{\kern0pt}host{\isachardot}{\kern0pt}sri{\isacharunderscore}{\kern0pt}derives}\ {\isacharbraceleft}{\kern0pt}{\isadigit{1}}{\isadigit{0}}{\isacharcomma}{\kern0pt}\ {\isadigit{1}}{\isadigit{1}}{\isacharbraceright}{\kern0pt}\ \isaconst{lvnAr}\ {\isacharparenleft}{\kern0pt}\isaconst{lvgAnte}\ \isaconst{sri{\isacharunderscore}{\kern0pt}cnfR}\ {\isacharparenleft}{\kern0pt}\isaconst{lvgKU}\ \isaconst{sri{\isacharunderscore}{\kern0pt}cnfR}{\isacharparenright}{\kern0pt}\ {\isacharparenleft}{\kern0pt}\isaconst{lvgKH}\ \isaconst{sri{\isacharunderscore}{\kern0pt}cnfR}{\isacharparenright}{\kern0pt}{\isacharparenright}{\kern0pt}\ {\isacharparenleft}{\kern0pt}\isaconst{sri{\isacharunderscore}{\kern0pt}tab{\isachardot}{\kern0pt}sgf{\isacharunderscore}{\kern0pt}gfix}\ {\isacharbraceleft}{\kern0pt}{\isadigit{1}}{\isadigit{0}}{\isacharcomma}{\kern0pt}\ {\isadigit{1}}{\isadigit{1}}{\isacharbraceright}{\kern0pt}\ \isaconst{lvnAr}{\isacharparenright}{\kern0pt}\ {\isacharparenleft}{\kern0pt}\isaconst{lvgB}\ \isaconst{sri{\isacharunderscore}{\kern0pt}cnfR}\ \isavar{a}{\isacharparenright}{\kern0pt}{\isacharparenright}{\kern0pt}\ {\isasymemptyset}\ {\isacharparenleft}{\kern0pt}\isactrlbold A\ \isactrlbold {\isasymcdot}\ {\isacharparenleft}{\kern0pt}\isactrlbold {\isasymlambda}{\isacharparenleft}{\kern0pt}\isactrlbold {\isasymnot}\isaconst{iChkD}\ \isabound{Chk}\ \isactrlbold v\isactrlsub {\isadigit{0}}\ \isaconst{cEq{\isadigit{0}}{\isadigit{1}}}{\isacharparenright}{\kern0pt}{\isacharparenright}{\kern0pt}{\isacharparenright}{\kern0pt}\ {\isasymand}\ {\isacharparenleft}{\kern0pt}{\isasymforall}\isabound{P}\ \isabound{c}{\isachardot}{\kern0pt}\ {\isacharparenleft}{\kern0pt}{\isasymemptyset}\ {\isasymturnstile}\ \isaconst{iChkD}\ \isabound{Chk}\ {\isacharparenleft}{\kern0pt}\isactrlbold n{\isasymlbrace}\isabound{P}{\isasymrbrace}{\isacharparenright}{\kern0pt}\ {\isacharparenleft}{\kern0pt}\isactrlbold n{\isasymlbrace}\isabound{c}{\isasymrbrace}{\isacharparenright}{\kern0pt}{\isacharparenright}{\kern0pt}\ {\isacharequal}{\kern0pt}\ \isaconst{prf{\isacharunderscore}{\kern0pt}derives{\isachardot}{\kern0pt}proves}\ {\isacharparenleft}{\kern0pt}\isaconst{sri{\isacharunderscore}{\kern0pt}host{\isachardot}{\kern0pt}sri{\isacharunderscore}{\kern0pt}derives}\ {\isacharbraceleft}{\kern0pt}{\isadigit{1}}{\isadigit{0}}{\isacharcomma}{\kern0pt}\ {\isadigit{1}}{\isadigit{1}}{\isacharbraceright}{\kern0pt}\ \isaconst{lvnAr}\ {\isacharparenleft}{\kern0pt}\isaconst{lvgAnte}\ \isaconst{sri{\isacharunderscore}{\kern0pt}cnfR}\ {\isacharparenleft}{\kern0pt}\isaconst{lvgKU}\ \isaconst{sri{\isacharunderscore}{\kern0pt}cnfR}{\isacharparenright}{\kern0pt}\ {\isacharparenleft}{\kern0pt}\isaconst{lvgKH}\ \isaconst{sri{\isacharunderscore}{\kern0pt}cnfR}{\isacharparenright}{\kern0pt}{\isacharparenright}{\kern0pt}\ {\isacharparenleft}{\kern0pt}\isaconst{sri{\isacharunderscore}{\kern0pt}tab{\isachardot}{\kern0pt}sgf{\isacharunderscore}{\kern0pt}gfix}\ {\isacharbraceleft}{\kern0pt}{\isadigit{1}}{\isadigit{0}}{\isacharcomma}{\kern0pt}\ {\isadigit{1}}{\isadigit{1}}{\isacharbraceright}{\kern0pt}\ \isaconst{lvnAr}{\isacharparenright}{\kern0pt}\ {\isacharparenleft}{\kern0pt}\isaconst{lvgB}\ \isaconst{sri{\isacharunderscore}{\kern0pt}cnfR}\ \isavar{a}{\isacharparenright}{\kern0pt}{\isacharparenright}{\kern0pt}\ \isabound{P}\ {\isasymemptyset}\ \isabound{c}{\isacharparenright}{\kern0pt}}%
}%
\SNIP{SIGA-Paper-Statements:thm:lcd-consistent-0}{%
\isakeywordONE{thm}\isamarkupfalse%
\ lcd{\isacharunderscore}{\kern0pt}consistent%
\isanewline%
}%
\SNIP{SIGA-Paper-Statements:thm:lcd-consistent-1}{%
\isa{{\isasymnot}\ \isaconst{prf{\isacharunderscore}{\kern0pt}derives{\isachardot}{\kern0pt}entails}\ {\isacharparenleft}{\kern0pt}\isaconst{sri{\isacharunderscore}{\kern0pt}host{\isachardot}{\kern0pt}sri{\isacharunderscore}{\kern0pt}derives}\ {\isacharbraceleft}{\kern0pt}{\isadigit{1}}{\isadigit{0}}{\isacharcomma}{\kern0pt}\ {\isadigit{1}}{\isadigit{1}}{\isacharbraceright}{\kern0pt}\ \isaconst{lvnAr}\ {\isacharparenleft}{\kern0pt}\isaconst{lvgAnte}\ \isaconst{sri{\isacharunderscore}{\kern0pt}cnfR}\ {\isacharparenleft}{\kern0pt}\isaconst{lvgKU}\ \isaconst{sri{\isacharunderscore}{\kern0pt}cnfR}{\isacharparenright}{\kern0pt}\ {\isacharparenleft}{\kern0pt}\isaconst{lvgKH}\ \isaconst{sri{\isacharunderscore}{\kern0pt}cnfR}{\isacharparenright}{\kern0pt}{\isacharparenright}{\kern0pt}\ {\isacharparenleft}{\kern0pt}\isaconst{sri{\isacharunderscore}{\kern0pt}tab{\isachardot}{\kern0pt}sgf{\isacharunderscore}{\kern0pt}gfix}\ {\isacharbraceleft}{\kern0pt}{\isadigit{1}}{\isadigit{0}}{\isacharcomma}{\kern0pt}\ {\isadigit{1}}{\isadigit{1}}{\isacharbraceright}{\kern0pt}\ \isaconst{lvnAr}{\isacharparenright}{\kern0pt}\ {\isacharparenleft}{\kern0pt}\isaconst{lvgB}\ \isaconst{sri{\isacharunderscore}{\kern0pt}cnfR}\ \isavar{a}{\isacharparenright}{\kern0pt}{\isacharparenright}{\kern0pt}\ {\isasymemptyset}\ {\isacharparenleft}{\kern0pt}\isactrlbold {\isadigit{0}}\ \isactrlbold {\isacharequal}{\kern0pt}\ \isactrlbold n{\isadigit{1}}{\isacharparenright}{\kern0pt}}%
}%
\SNIP{SIGA-Paper-Statements:thm:lcd-consistent0-0}{%
\isakeywordONE{thm}\isamarkupfalse%
\ lcd{\isacharunderscore}{\kern0pt}consistent{\isadigit{0}}%
\isanewline%
}%
\SNIP{SIGA-Paper-Statements:thm:lcd-consistent0-1}{%
\isa{{\isasymnot}\ \isaconst{prf{\isacharunderscore}{\kern0pt}derives{\isachardot}{\kern0pt}entails}\ {\isacharparenleft}{\kern0pt}\isaconst{sri{\isacharunderscore}{\kern0pt}host{\isachardot}{\kern0pt}sri{\isacharunderscore}{\kern0pt}derives}\ {\isacharbraceleft}{\kern0pt}{\isadigit{1}}{\isadigit{0}}{\isacharcomma}{\kern0pt}\ {\isadigit{1}}{\isadigit{1}}{\isacharbraceright}{\kern0pt}\ \isaconst{lvnAr}\ {\isacharparenleft}{\kern0pt}\isaconst{lvgAnte}\ \isaconst{sri{\isacharunderscore}{\kern0pt}cnfR}\ {\isacharparenleft}{\kern0pt}\isaconst{lvgKU}\ \isaconst{sri{\isacharunderscore}{\kern0pt}cnfR}{\isacharparenright}{\kern0pt}\ {\isacharparenleft}{\kern0pt}\isaconst{lvgKH}\ \isaconst{sri{\isacharunderscore}{\kern0pt}cnfR}{\isacharparenright}{\kern0pt}{\isacharparenright}{\kern0pt}\ {\isacharparenleft}{\kern0pt}\isaconst{sri{\isacharunderscore}{\kern0pt}tab{\isachardot}{\kern0pt}sgf{\isacharunderscore}{\kern0pt}gfix}\ {\isacharbraceleft}{\kern0pt}{\isadigit{1}}{\isadigit{0}}{\isacharcomma}{\kern0pt}\ {\isadigit{1}}{\isadigit{1}}{\isacharbraceright}{\kern0pt}\ \isaconst{lvnAr}{\isacharparenright}{\kern0pt}\ {\isacharparenleft}{\kern0pt}{\isasymlambda}{\isacharunderscore}{\kern0pt}\ {\isacharunderscore}{\kern0pt}{\isachardot}{\kern0pt}\ {\isacharbrackleft}{\kern0pt}{\isacharbrackright}{\kern0pt}{\isacharparenright}{\kern0pt}{\isacharparenright}{\kern0pt}\ {\isasymemptyset}\ {\isacharparenleft}{\kern0pt}\isactrlbold {\isadigit{0}}\ \isactrlbold {\isacharequal}{\kern0pt}\ \isactrlbold n{\isadigit{1}}{\isacharparenright}{\kern0pt}}%
}%
\SNIP{SIGA-Paper-Statements:thm:lcd-fin-lt-om-0}{%
\isakeywordONE{thm}\isamarkupfalse%
\ lcd{\isacharunderscore}{\kern0pt}fin{\isacharunderscore}{\kern0pt}lt{\isacharunderscore}{\kern0pt}om%
\isanewline%
}%
\SNIP{SIGA-Paper-Statements:thm:lcd-fin-lt-om-1}{%
\isa{\isaconst{sri{\isacharunderscore}{\kern0pt}cnf{\isacharunderscore}{\kern0pt}lt}\ {\isacharparenleft}{\kern0pt}\isaconst{veb{\isacharunderscore}{\kern0pt}code}\ {\isacharparenleft}{\kern0pt}\isaconst{vfin}\ \isavar{n}{\isacharparenright}{\kern0pt}{\isacharparenright}{\kern0pt}\ {\isacharparenleft}{\kern0pt}\isaconst{veb{\isacharunderscore}{\kern0pt}code}\ {\isacharparenleft}{\kern0pt}\isaconst{VPhi}\ \isaconst{VZ}\ {\isacharparenleft}{\kern0pt}\isaconst{vfin}\ {\isadigit{1}}{\isacharparenright}{\kern0pt}\ \isaconst{VZ}{\isacharparenright}{\kern0pt}{\isacharparenright}{\kern0pt}}%
}%
\SNIP{SIGA-Paper-Statements:thm:lcd-om-lt-om1-0}{%
\isakeywordONE{thm}\isamarkupfalse%
\ lcd{\isacharunderscore}{\kern0pt}om{\isacharunderscore}{\kern0pt}lt{\isacharunderscore}{\kern0pt}om{\isadigit{1}}%
\isanewline%
}%
\SNIP{SIGA-Paper-Statements:thm:lcd-om-lt-om1-1}{%
\isa{\isaconst{sri{\isacharunderscore}{\kern0pt}cnf{\isacharunderscore}{\kern0pt}lt}\ {\isacharparenleft}{\kern0pt}\isaconst{veb{\isacharunderscore}{\kern0pt}code}\ {\isacharparenleft}{\kern0pt}\isaconst{VPhi}\ \isaconst{VZ}\ {\isacharparenleft}{\kern0pt}\isaconst{vfin}\ {\isadigit{1}}{\isacharparenright}{\kern0pt}\ \isaconst{VZ}{\isacharparenright}{\kern0pt}{\isacharparenright}{\kern0pt}\ {\isacharparenleft}{\kern0pt}\isaconst{veb{\isacharunderscore}{\kern0pt}code}\ {\isacharparenleft}{\kern0pt}\isaconst{VPhi}\ \isaconst{VZ}\ {\isacharparenleft}{\kern0pt}\isaconst{vfin}\ {\isadigit{1}}{\isacharparenright}{\kern0pt}\ {\isacharparenleft}{\kern0pt}\isaconst{vfin}\ {\isadigit{1}}{\isacharparenright}{\kern0pt}{\isacharparenright}{\kern0pt}{\isacharparenright}{\kern0pt}}%
}%
\SNIP{SIGA-Paper-Statements:thm:lcx-cross-pair-0}{%
\isakeywordONE{thm}\isamarkupfalse%
\ lcx{\isacharunderscore}{\kern0pt}cross{\isacharunderscore}{\kern0pt}pair%
\isanewline%
}%
\SNIP{SIGA-Paper-Statements:thm:lcx-cross-pair-1}{%
\isa{\isaconst{sri{\isacharunderscore}{\kern0pt}cnf{\isacharunderscore}{\kern0pt}lt}\ \isavar{a}\ \isavar{b}\ {\isasymLongrightarrow}\ \isaconst{prf{\isacharunderscore}{\kern0pt}derives{\isachardot}{\kern0pt}entails}\ {\isacharparenleft}{\kern0pt}\isaconst{sri{\isacharunderscore}{\kern0pt}host{\isachardot}{\kern0pt}sri{\isacharunderscore}{\kern0pt}derives}\ {\isacharbraceleft}{\kern0pt}{\isadigit{1}}{\isadigit{0}}{\isacharcomma}{\kern0pt}\ {\isadigit{1}}{\isadigit{1}}{\isacharbraceright}{\kern0pt}\ \isaconst{lvnAr}\ {\isacharparenleft}{\kern0pt}\isaconst{lvgAnte}\ \isaconst{sri{\isacharunderscore}{\kern0pt}cnfR}\ {\isacharparenleft}{\kern0pt}\isaconst{lvgKU}\ \isaconst{sri{\isacharunderscore}{\kern0pt}cnfR}{\isacharparenright}{\kern0pt}\ {\isacharparenleft}{\kern0pt}\isaconst{lvgKH}\ \isaconst{sri{\isacharunderscore}{\kern0pt}cnfR}{\isacharparenright}{\kern0pt}{\isacharparenright}{\kern0pt}\ {\isacharparenleft}{\kern0pt}\isaconst{sri{\isacharunderscore}{\kern0pt}tab{\isachardot}{\kern0pt}sgf{\isacharunderscore}{\kern0pt}gfix}\ {\isacharbraceleft}{\kern0pt}{\isadigit{1}}{\isadigit{0}}{\isacharcomma}{\kern0pt}\ {\isadigit{1}}{\isadigit{1}}{\isacharbraceright}{\kern0pt}\ \isaconst{lvnAr}{\isacharparenright}{\kern0pt}\ {\isacharparenleft}{\kern0pt}\isaconst{lvgB}\ \isaconst{sri{\isacharunderscore}{\kern0pt}cnfR}\ \isavar{b}{\isacharparenright}{\kern0pt}{\isacharparenright}{\kern0pt}\ {\isasymemptyset}\ {\isacharparenleft}{\kern0pt}\isaconst{lvgCon}\ \isaconst{sri{\isacharunderscore}{\kern0pt}cnfR}\ \isavar{a}{\isacharparenright}{\kern0pt}\ {\isasymand}\ {\isasymnot}\ \isaconst{prf{\isacharunderscore}{\kern0pt}derives{\isachardot}{\kern0pt}entails}\ {\isacharparenleft}{\kern0pt}\isaconst{sri{\isacharunderscore}{\kern0pt}host{\isachardot}{\kern0pt}sri{\isacharunderscore}{\kern0pt}derives}\ {\isacharbraceleft}{\kern0pt}{\isadigit{1}}{\isadigit{0}}{\isacharcomma}{\kern0pt}\ {\isadigit{1}}{\isadigit{1}}{\isacharbraceright}{\kern0pt}\ \isaconst{lvnAr}\ {\isacharparenleft}{\kern0pt}\isaconst{lvgAnte}\ \isaconst{sri{\isacharunderscore}{\kern0pt}cnfR}\ {\isacharparenleft}{\kern0pt}\isaconst{lvgKU}\ \isaconst{sri{\isacharunderscore}{\kern0pt}cnfR}{\isacharparenright}{\kern0pt}\ {\isacharparenleft}{\kern0pt}\isaconst{lvgKH}\ \isaconst{sri{\isacharunderscore}{\kern0pt}cnfR}{\isacharparenright}{\kern0pt}{\isacharparenright}{\kern0pt}\ {\isacharparenleft}{\kern0pt}\isaconst{sri{\isacharunderscore}{\kern0pt}tab{\isachardot}{\kern0pt}sgf{\isacharunderscore}{\kern0pt}gfix}\ {\isacharbraceleft}{\kern0pt}{\isadigit{1}}{\isadigit{0}}{\isacharcomma}{\kern0pt}\ {\isadigit{1}}{\isadigit{1}}{\isacharbraceright}{\kern0pt}\ \isaconst{lvnAr}{\isacharparenright}{\kern0pt}\ {\isacharparenleft}{\kern0pt}\isaconst{lvgB}\ \isaconst{sri{\isacharunderscore}{\kern0pt}cnfR}\ \isavar{a}{\isacharparenright}{\kern0pt}{\isacharparenright}{\kern0pt}\ {\isasymemptyset}\ {\isacharparenleft}{\kern0pt}\isaconst{lvgCon}\ \isaconst{sri{\isacharunderscore}{\kern0pt}cnfR}\ \isavar{a}{\isacharparenright}{\kern0pt}}%
}%
\SNIP{SIGA-Paper-Statements:thm:lcx-cross-pair-faithful-0}{%
\isakeywordONE{thm}\isamarkupfalse%
\ lcx{\isacharunderscore}{\kern0pt}cross{\isacharunderscore}{\kern0pt}pair{\isacharunderscore}{\kern0pt}faithful%
\isanewline%
}%
\SNIP{SIGA-Paper-Statements:thm:lcx-cross-pair-faithful-1}{%
\isa{\isaconst{sri{\isacharunderscore}{\kern0pt}cnf{\isacharunderscore}{\kern0pt}lt}\ \isavar{a}\ \isavar{b}\ {\isasymLongrightarrow}\ {\isasymforall}\isabound{Chk}{\isachardot}{\kern0pt}\ \isabound{Chk}\ {\isacharequal}{\kern0pt}\ \isaconst{drvChkIdxG}\ {\isacharparenleft}{\kern0pt}\isaconst{lvgL}\ \isaconst{sri{\isacharunderscore}{\kern0pt}cnfR}\ \isavar{a}{\isacharparenright}{\kern0pt}\ {\isasymlongrightarrow}\ \isaconst{prf{\isacharunderscore}{\kern0pt}derives{\isachardot}{\kern0pt}entails}\ {\isacharparenleft}{\kern0pt}\isaconst{sri{\isacharunderscore}{\kern0pt}host{\isachardot}{\kern0pt}sri{\isacharunderscore}{\kern0pt}derives}\ {\isacharbraceleft}{\kern0pt}{\isadigit{1}}{\isadigit{0}}{\isacharcomma}{\kern0pt}\ {\isadigit{1}}{\isadigit{1}}{\isacharbraceright}{\kern0pt}\ \isaconst{lvnAr}\ {\isacharparenleft}{\kern0pt}\isaconst{lvgAnte}\ \isaconst{sri{\isacharunderscore}{\kern0pt}cnfR}\ {\isacharparenleft}{\kern0pt}\isaconst{lvgKU}\ \isaconst{sri{\isacharunderscore}{\kern0pt}cnfR}{\isacharparenright}{\kern0pt}\ {\isacharparenleft}{\kern0pt}\isaconst{lvgKH}\ \isaconst{sri{\isacharunderscore}{\kern0pt}cnfR}{\isacharparenright}{\kern0pt}{\isacharparenright}{\kern0pt}\ {\isacharparenleft}{\kern0pt}\isaconst{sri{\isacharunderscore}{\kern0pt}tab{\isachardot}{\kern0pt}sgf{\isacharunderscore}{\kern0pt}gfix}\ {\isacharbraceleft}{\kern0pt}{\isadigit{1}}{\isadigit{0}}{\isacharcomma}{\kern0pt}\ {\isadigit{1}}{\isadigit{1}}{\isacharbraceright}{\kern0pt}\ \isaconst{lvnAr}{\isacharparenright}{\kern0pt}\ {\isacharparenleft}{\kern0pt}\isaconst{lvgB}\ \isaconst{sri{\isacharunderscore}{\kern0pt}cnfR}\ \isavar{b}{\isacharparenright}{\kern0pt}{\isacharparenright}{\kern0pt}\ {\isasymemptyset}\ {\isacharparenleft}{\kern0pt}\isactrlbold A\ \isactrlbold {\isasymcdot}\ {\isacharparenleft}{\kern0pt}\isactrlbold {\isasymlambda}{\isacharparenleft}{\kern0pt}\isactrlbold {\isasymnot}\isaconst{iChkD}\ \isabound{Chk}\ \isactrlbold v\isactrlsub {\isadigit{0}}\ \isaconst{cEq{\isadigit{0}}{\isadigit{1}}}{\isacharparenright}{\kern0pt}{\isacharparenright}{\kern0pt}{\isacharparenright}{\kern0pt}\ {\isasymand}\ {\isasymnot}\ \isaconst{prf{\isacharunderscore}{\kern0pt}derives{\isachardot}{\kern0pt}entails}\ {\isacharparenleft}{\kern0pt}\isaconst{sri{\isacharunderscore}{\kern0pt}host{\isachardot}{\kern0pt}sri{\isacharunderscore}{\kern0pt}derives}\ {\isacharbraceleft}{\kern0pt}{\isadigit{1}}{\isadigit{0}}{\isacharcomma}{\kern0pt}\ {\isadigit{1}}{\isadigit{1}}{\isacharbraceright}{\kern0pt}\ \isaconst{lvnAr}\ {\isacharparenleft}{\kern0pt}\isaconst{lvgAnte}\ \isaconst{sri{\isacharunderscore}{\kern0pt}cnfR}\ {\isacharparenleft}{\kern0pt}\isaconst{lvgKU}\ \isaconst{sri{\isacharunderscore}{\kern0pt}cnfR}{\isacharparenright}{\kern0pt}\ {\isacharparenleft}{\kern0pt}\isaconst{lvgKH}\ \isaconst{sri{\isacharunderscore}{\kern0pt}cnfR}{\isacharparenright}{\kern0pt}{\isacharparenright}{\kern0pt}\ {\isacharparenleft}{\kern0pt}\isaconst{sri{\isacharunderscore}{\kern0pt}tab{\isachardot}{\kern0pt}sgf{\isacharunderscore}{\kern0pt}gfix}\ {\isacharbraceleft}{\kern0pt}{\isadigit{1}}{\isadigit{0}}{\isacharcomma}{\kern0pt}\ {\isadigit{1}}{\isadigit{1}}{\isacharbraceright}{\kern0pt}\ \isaconst{lvnAr}{\isacharparenright}{\kern0pt}\ {\isacharparenleft}{\kern0pt}\isaconst{lvgB}\ \isaconst{sri{\isacharunderscore}{\kern0pt}cnfR}\ \isavar{a}{\isacharparenright}{\kern0pt}{\isacharparenright}{\kern0pt}\ {\isasymemptyset}\ {\isacharparenleft}{\kern0pt}\isactrlbold A\ \isactrlbold {\isasymcdot}\ {\isacharparenleft}{\kern0pt}\isactrlbold {\isasymlambda}{\isacharparenleft}{\kern0pt}\isactrlbold {\isasymnot}\isaconst{iChkD}\ \isabound{Chk}\ \isactrlbold v\isactrlsub {\isadigit{0}}\ \isaconst{cEq{\isadigit{0}}{\isadigit{1}}}{\isacharparenright}{\kern0pt}{\isacharparenright}{\kern0pt}{\isacharparenright}{\kern0pt}\ {\isasymand}\ {\isacharparenleft}{\kern0pt}{\isasymforall}\isabound{P}\ \isabound{c}{\isachardot}{\kern0pt}\ {\isacharparenleft}{\kern0pt}{\isasymemptyset}\ {\isasymturnstile}\ \isaconst{iChkD}\ \isabound{Chk}\ {\isacharparenleft}{\kern0pt}\isactrlbold n{\isasymlbrace}\isabound{P}{\isasymrbrace}{\isacharparenright}{\kern0pt}\ {\isacharparenleft}{\kern0pt}\isactrlbold n{\isasymlbrace}\isabound{c}{\isasymrbrace}{\isacharparenright}{\kern0pt}{\isacharparenright}{\kern0pt}\ {\isacharequal}{\kern0pt}\ \isaconst{prf{\isacharunderscore}{\kern0pt}derives{\isachardot}{\kern0pt}proves}\ {\isacharparenleft}{\kern0pt}\isaconst{sri{\isacharunderscore}{\kern0pt}host{\isachardot}{\kern0pt}sri{\isacharunderscore}{\kern0pt}derives}\ {\isacharbraceleft}{\kern0pt}{\isadigit{1}}{\isadigit{0}}{\isacharcomma}{\kern0pt}\ {\isadigit{1}}{\isadigit{1}}{\isacharbraceright}{\kern0pt}\ \isaconst{lvnAr}\ {\isacharparenleft}{\kern0pt}\isaconst{lvgAnte}\ \isaconst{sri{\isacharunderscore}{\kern0pt}cnfR}\ {\isacharparenleft}{\kern0pt}\isaconst{lvgKU}\ \isaconst{sri{\isacharunderscore}{\kern0pt}cnfR}{\isacharparenright}{\kern0pt}\ {\isacharparenleft}{\kern0pt}\isaconst{lvgKH}\ \isaconst{sri{\isacharunderscore}{\kern0pt}cnfR}{\isacharparenright}{\kern0pt}{\isacharparenright}{\kern0pt}\ {\isacharparenleft}{\kern0pt}\isaconst{sri{\isacharunderscore}{\kern0pt}tab{\isachardot}{\kern0pt}sgf{\isacharunderscore}{\kern0pt}gfix}\ {\isacharbraceleft}{\kern0pt}{\isadigit{1}}{\isadigit{0}}{\isacharcomma}{\kern0pt}\ {\isadigit{1}}{\isadigit{1}}{\isacharbraceright}{\kern0pt}\ \isaconst{lvnAr}{\isacharparenright}{\kern0pt}\ {\isacharparenleft}{\kern0pt}\isaconst{lvgB}\ \isaconst{sri{\isacharunderscore}{\kern0pt}cnfR}\ \isavar{a}{\isacharparenright}{\kern0pt}{\isacharparenright}{\kern0pt}\ \isabound{P}\ {\isasymemptyset}\ \isabound{c}{\isacharparenright}{\kern0pt}}%
}%
\SNIP{SIGA-Paper-Statements:thm:lcx-cross-pair-fin-om-0}{%
\isakeywordONE{thm}\isamarkupfalse%
\ lcx{\isacharunderscore}{\kern0pt}cross{\isacharunderscore}{\kern0pt}pair{\isacharunderscore}{\kern0pt}fin{\isacharunderscore}{\kern0pt}om%
\isanewline%
}%
\SNIP{SIGA-Paper-Statements:thm:lcx-cross-pair-fin-om-1}{%
\isa{{\isasymforall}\isabound{Chk}{\isachardot}{\kern0pt}\ \isabound{Chk}\ {\isacharequal}{\kern0pt}\ \isaconst{drvChkIdxG}\ {\isacharparenleft}{\kern0pt}\isaconst{lvgL}\ \isaconst{sri{\isacharunderscore}{\kern0pt}cnfR}\ {\isacharparenleft}{\kern0pt}\isaconst{veb{\isacharunderscore}{\kern0pt}code}\ {\isacharparenleft}{\kern0pt}\isaconst{vfin}\ \isavar{n}{\isacharparenright}{\kern0pt}{\isacharparenright}{\kern0pt}{\isacharparenright}{\kern0pt}\ {\isasymlongrightarrow}\ \isaconst{prf{\isacharunderscore}{\kern0pt}derives{\isachardot}{\kern0pt}entails}\ {\isacharparenleft}{\kern0pt}\isaconst{sri{\isacharunderscore}{\kern0pt}host{\isachardot}{\kern0pt}sri{\isacharunderscore}{\kern0pt}derives}\ {\isacharbraceleft}{\kern0pt}{\isadigit{1}}{\isadigit{0}}{\isacharcomma}{\kern0pt}\ {\isadigit{1}}{\isadigit{1}}{\isacharbraceright}{\kern0pt}\ \isaconst{lvnAr}\ {\isacharparenleft}{\kern0pt}\isaconst{lvgAnte}\ \isaconst{sri{\isacharunderscore}{\kern0pt}cnfR}\ {\isacharparenleft}{\kern0pt}\isaconst{lvgKU}\ \isaconst{sri{\isacharunderscore}{\kern0pt}cnfR}{\isacharparenright}{\kern0pt}\ {\isacharparenleft}{\kern0pt}\isaconst{lvgKH}\ \isaconst{sri{\isacharunderscore}{\kern0pt}cnfR}{\isacharparenright}{\kern0pt}{\isacharparenright}{\kern0pt}\ {\isacharparenleft}{\kern0pt}\isaconst{sri{\isacharunderscore}{\kern0pt}tab{\isachardot}{\kern0pt}sgf{\isacharunderscore}{\kern0pt}gfix}\ {\isacharbraceleft}{\kern0pt}{\isadigit{1}}{\isadigit{0}}{\isacharcomma}{\kern0pt}\ {\isadigit{1}}{\isadigit{1}}{\isacharbraceright}{\kern0pt}\ \isaconst{lvnAr}{\isacharparenright}{\kern0pt}\ {\isacharparenleft}{\kern0pt}\isaconst{lvgB}\ \isaconst{sri{\isacharunderscore}{\kern0pt}cnfR}\ {\isacharparenleft}{\kern0pt}\isaconst{veb{\isacharunderscore}{\kern0pt}code}\ {\isacharparenleft}{\kern0pt}\isaconst{VPhi}\ \isaconst{VZ}\ {\isacharparenleft}{\kern0pt}\isaconst{vfin}\ {\isadigit{1}}{\isacharparenright}{\kern0pt}\ \isaconst{VZ}{\isacharparenright}{\kern0pt}{\isacharparenright}{\kern0pt}{\isacharparenright}{\kern0pt}{\isacharparenright}{\kern0pt}\ {\isasymemptyset}\ {\isacharparenleft}{\kern0pt}\isactrlbold A\ \isactrlbold {\isasymcdot}\ {\isacharparenleft}{\kern0pt}\isactrlbold {\isasymlambda}{\isacharparenleft}{\kern0pt}\isactrlbold {\isasymnot}\isaconst{iChkD}\ \isabound{Chk}\ \isactrlbold v\isactrlsub {\isadigit{0}}\ \isaconst{cEq{\isadigit{0}}{\isadigit{1}}}{\isacharparenright}{\kern0pt}{\isacharparenright}{\kern0pt}{\isacharparenright}{\kern0pt}\ {\isasymand}\ {\isasymnot}\ \isaconst{prf{\isacharunderscore}{\kern0pt}derives{\isachardot}{\kern0pt}entails}\ {\isacharparenleft}{\kern0pt}\isaconst{sri{\isacharunderscore}{\kern0pt}host{\isachardot}{\kern0pt}sri{\isacharunderscore}{\kern0pt}derives}\ {\isacharbraceleft}{\kern0pt}{\isadigit{1}}{\isadigit{0}}{\isacharcomma}{\kern0pt}\ {\isadigit{1}}{\isadigit{1}}{\isacharbraceright}{\kern0pt}\ \isaconst{lvnAr}\ {\isacharparenleft}{\kern0pt}\isaconst{lvgAnte}\ \isaconst{sri{\isacharunderscore}{\kern0pt}cnfR}\ {\isacharparenleft}{\kern0pt}\isaconst{lvgKU}\ \isaconst{sri{\isacharunderscore}{\kern0pt}cnfR}{\isacharparenright}{\kern0pt}\ {\isacharparenleft}{\kern0pt}\isaconst{lvgKH}\ \isaconst{sri{\isacharunderscore}{\kern0pt}cnfR}{\isacharparenright}{\kern0pt}{\isacharparenright}{\kern0pt}\ {\isacharparenleft}{\kern0pt}\isaconst{sri{\isacharunderscore}{\kern0pt}tab{\isachardot}{\kern0pt}sgf{\isacharunderscore}{\kern0pt}gfix}\ {\isacharbraceleft}{\kern0pt}{\isadigit{1}}{\isadigit{0}}{\isacharcomma}{\kern0pt}\ {\isadigit{1}}{\isadigit{1}}{\isacharbraceright}{\kern0pt}\ \isaconst{lvnAr}{\isacharparenright}{\kern0pt}\ {\isacharparenleft}{\kern0pt}\isaconst{lvgB}\ \isaconst{sri{\isacharunderscore}{\kern0pt}cnfR}\ {\isacharparenleft}{\kern0pt}\isaconst{veb{\isacharunderscore}{\kern0pt}code}\ {\isacharparenleft}{\kern0pt}\isaconst{vfin}\ \isavar{n}{\isacharparenright}{\kern0pt}{\isacharparenright}{\kern0pt}{\isacharparenright}{\kern0pt}{\isacharparenright}{\kern0pt}\ {\isasymemptyset}\ {\isacharparenleft}{\kern0pt}\isactrlbold A\ \isactrlbold {\isasymcdot}\ {\isacharparenleft}{\kern0pt}\isactrlbold {\isasymlambda}{\isacharparenleft}{\kern0pt}\isactrlbold {\isasymnot}\isaconst{iChkD}\ \isabound{Chk}\ \isactrlbold v\isactrlsub {\isadigit{0}}\ \isaconst{cEq{\isadigit{0}}{\isadigit{1}}}{\isacharparenright}{\kern0pt}{\isacharparenright}{\kern0pt}{\isacharparenright}{\kern0pt}\ {\isasymand}\ {\isacharparenleft}{\kern0pt}{\isasymforall}\isabound{P}\ \isabound{c}{\isachardot}{\kern0pt}\ {\isacharparenleft}{\kern0pt}{\isasymemptyset}\ {\isasymturnstile}\ \isaconst{iChkD}\ \isabound{Chk}\ {\isacharparenleft}{\kern0pt}\isactrlbold n{\isasymlbrace}\isabound{P}{\isasymrbrace}{\isacharparenright}{\kern0pt}\ {\isacharparenleft}{\kern0pt}\isactrlbold n{\isasymlbrace}\isabound{c}{\isasymrbrace}{\isacharparenright}{\kern0pt}{\isacharparenright}{\kern0pt}\ {\isacharequal}{\kern0pt}\ \isaconst{prf{\isacharunderscore}{\kern0pt}derives{\isachardot}{\kern0pt}proves}\ {\isacharparenleft}{\kern0pt}\isaconst{sri{\isacharunderscore}{\kern0pt}host{\isachardot}{\kern0pt}sri{\isacharunderscore}{\kern0pt}derives}\ {\isacharbraceleft}{\kern0pt}{\isadigit{1}}{\isadigit{0}}{\isacharcomma}{\kern0pt}\ {\isadigit{1}}{\isadigit{1}}{\isacharbraceright}{\kern0pt}\ \isaconst{lvnAr}\ {\isacharparenleft}{\kern0pt}\isaconst{lvgAnte}\ \isaconst{sri{\isacharunderscore}{\kern0pt}cnfR}\ {\isacharparenleft}{\kern0pt}\isaconst{lvgKU}\ \isaconst{sri{\isacharunderscore}{\kern0pt}cnfR}{\isacharparenright}{\kern0pt}\ {\isacharparenleft}{\kern0pt}\isaconst{lvgKH}\ \isaconst{sri{\isacharunderscore}{\kern0pt}cnfR}{\isacharparenright}{\kern0pt}{\isacharparenright}{\kern0pt}\ {\isacharparenleft}{\kern0pt}\isaconst{sri{\isacharunderscore}{\kern0pt}tab{\isachardot}{\kern0pt}sgf{\isacharunderscore}{\kern0pt}gfix}\ {\isacharbraceleft}{\kern0pt}{\isadigit{1}}{\isadigit{0}}{\isacharcomma}{\kern0pt}\ {\isadigit{1}}{\isadigit{1}}{\isacharbraceright}{\kern0pt}\ \isaconst{lvnAr}{\isacharparenright}{\kern0pt}\ {\isacharparenleft}{\kern0pt}\isaconst{lvgB}\ \isaconst{sri{\isacharunderscore}{\kern0pt}cnfR}\ {\isacharparenleft}{\kern0pt}\isaconst{veb{\isacharunderscore}{\kern0pt}code}\ {\isacharparenleft}{\kern0pt}\isaconst{vfin}\ \isavar{n}{\isacharparenright}{\kern0pt}{\isacharparenright}{\kern0pt}{\isacharparenright}{\kern0pt}{\isacharparenright}{\kern0pt}\ \isabound{P}\ {\isasymemptyset}\ \isabound{c}{\isacharparenright}{\kern0pt}}%
}%
\SNIP{SIGA-Paper-Statements:thm:lcx-cross-pair-om-om1-0}{%
\isakeywordONE{thm}\isamarkupfalse%
\ lcx{\isacharunderscore}{\kern0pt}cross{\isacharunderscore}{\kern0pt}pair{\isacharunderscore}{\kern0pt}om{\isacharunderscore}{\kern0pt}om{\isadigit{1}}%
\isanewline%
}%
\SNIP{SIGA-Paper-Statements:thm:lcx-cross-pair-om-om1-1}{%
\isa{{\isasymforall}\isabound{Chk}{\isachardot}{\kern0pt}\ \isabound{Chk}\ {\isacharequal}{\kern0pt}\ \isaconst{drvChkIdxG}\ {\isacharparenleft}{\kern0pt}\isaconst{lvgL}\ \isaconst{sri{\isacharunderscore}{\kern0pt}cnfR}\ {\isacharparenleft}{\kern0pt}\isaconst{veb{\isacharunderscore}{\kern0pt}code}\ {\isacharparenleft}{\kern0pt}\isaconst{VPhi}\ \isaconst{VZ}\ {\isacharparenleft}{\kern0pt}\isaconst{vfin}\ {\isadigit{1}}{\isacharparenright}{\kern0pt}\ \isaconst{VZ}{\isacharparenright}{\kern0pt}{\isacharparenright}{\kern0pt}{\isacharparenright}{\kern0pt}\ {\isasymlongrightarrow}\ \isaconst{prf{\isacharunderscore}{\kern0pt}derives{\isachardot}{\kern0pt}entails}\ {\isacharparenleft}{\kern0pt}\isaconst{sri{\isacharunderscore}{\kern0pt}host{\isachardot}{\kern0pt}sri{\isacharunderscore}{\kern0pt}derives}\ {\isacharbraceleft}{\kern0pt}{\isadigit{1}}{\isadigit{0}}{\isacharcomma}{\kern0pt}\ {\isadigit{1}}{\isadigit{1}}{\isacharbraceright}{\kern0pt}\ \isaconst{lvnAr}\ {\isacharparenleft}{\kern0pt}\isaconst{lvgAnte}\ \isaconst{sri{\isacharunderscore}{\kern0pt}cnfR}\ {\isacharparenleft}{\kern0pt}\isaconst{lvgKU}\ \isaconst{sri{\isacharunderscore}{\kern0pt}cnfR}{\isacharparenright}{\kern0pt}\ {\isacharparenleft}{\kern0pt}\isaconst{lvgKH}\ \isaconst{sri{\isacharunderscore}{\kern0pt}cnfR}{\isacharparenright}{\kern0pt}{\isacharparenright}{\kern0pt}\ {\isacharparenleft}{\kern0pt}\isaconst{sri{\isacharunderscore}{\kern0pt}tab{\isachardot}{\kern0pt}sgf{\isacharunderscore}{\kern0pt}gfix}\ {\isacharbraceleft}{\kern0pt}{\isadigit{1}}{\isadigit{0}}{\isacharcomma}{\kern0pt}\ {\isadigit{1}}{\isadigit{1}}{\isacharbraceright}{\kern0pt}\ \isaconst{lvnAr}{\isacharparenright}{\kern0pt}\ {\isacharparenleft}{\kern0pt}\isaconst{lvgB}\ \isaconst{sri{\isacharunderscore}{\kern0pt}cnfR}\ {\isacharparenleft}{\kern0pt}\isaconst{veb{\isacharunderscore}{\kern0pt}code}\ {\isacharparenleft}{\kern0pt}\isaconst{VPhi}\ \isaconst{VZ}\ {\isacharparenleft}{\kern0pt}\isaconst{vfin}\ {\isadigit{1}}{\isacharparenright}{\kern0pt}\ {\isacharparenleft}{\kern0pt}\isaconst{vfin}\ {\isadigit{1}}{\isacharparenright}{\kern0pt}{\isacharparenright}{\kern0pt}{\isacharparenright}{\kern0pt}{\isacharparenright}{\kern0pt}{\isacharparenright}{\kern0pt}\ {\isasymemptyset}\ {\isacharparenleft}{\kern0pt}\isactrlbold A\ \isactrlbold {\isasymcdot}\ {\isacharparenleft}{\kern0pt}\isactrlbold {\isasymlambda}{\isacharparenleft}{\kern0pt}\isactrlbold {\isasymnot}\isaconst{iChkD}\ \isabound{Chk}\ \isactrlbold v\isactrlsub {\isadigit{0}}\ \isaconst{cEq{\isadigit{0}}{\isadigit{1}}}{\isacharparenright}{\kern0pt}{\isacharparenright}{\kern0pt}{\isacharparenright}{\kern0pt}\ {\isasymand}\ {\isasymnot}\ \isaconst{prf{\isacharunderscore}{\kern0pt}derives{\isachardot}{\kern0pt}entails}\ {\isacharparenleft}{\kern0pt}\isaconst{sri{\isacharunderscore}{\kern0pt}host{\isachardot}{\kern0pt}sri{\isacharunderscore}{\kern0pt}derives}\ {\isacharbraceleft}{\kern0pt}{\isadigit{1}}{\isadigit{0}}{\isacharcomma}{\kern0pt}\ {\isadigit{1}}{\isadigit{1}}{\isacharbraceright}{\kern0pt}\ \isaconst{lvnAr}\ {\isacharparenleft}{\kern0pt}\isaconst{lvgAnte}\ \isaconst{sri{\isacharunderscore}{\kern0pt}cnfR}\ {\isacharparenleft}{\kern0pt}\isaconst{lvgKU}\ \isaconst{sri{\isacharunderscore}{\kern0pt}cnfR}{\isacharparenright}{\kern0pt}\ {\isacharparenleft}{\kern0pt}\isaconst{lvgKH}\ \isaconst{sri{\isacharunderscore}{\kern0pt}cnfR}{\isacharparenright}{\kern0pt}{\isacharparenright}{\kern0pt}\ {\isacharparenleft}{\kern0pt}\isaconst{sri{\isacharunderscore}{\kern0pt}tab{\isachardot}{\kern0pt}sgf{\isacharunderscore}{\kern0pt}gfix}\ {\isacharbraceleft}{\kern0pt}{\isadigit{1}}{\isadigit{0}}{\isacharcomma}{\kern0pt}\ {\isadigit{1}}{\isadigit{1}}{\isacharbraceright}{\kern0pt}\ \isaconst{lvnAr}{\isacharparenright}{\kern0pt}\ {\isacharparenleft}{\kern0pt}\isaconst{lvgB}\ \isaconst{sri{\isacharunderscore}{\kern0pt}cnfR}\ {\isacharparenleft}{\kern0pt}\isaconst{veb{\isacharunderscore}{\kern0pt}code}\ {\isacharparenleft}{\kern0pt}\isaconst{VPhi}\ \isaconst{VZ}\ {\isacharparenleft}{\kern0pt}\isaconst{vfin}\ {\isadigit{1}}{\isacharparenright}{\kern0pt}\ \isaconst{VZ}{\isacharparenright}{\kern0pt}{\isacharparenright}{\kern0pt}{\isacharparenright}{\kern0pt}{\isacharparenright}{\kern0pt}\ {\isasymemptyset}\ {\isacharparenleft}{\kern0pt}\isactrlbold A\ \isactrlbold {\isasymcdot}\ {\isacharparenleft}{\kern0pt}\isactrlbold {\isasymlambda}{\isacharparenleft}{\kern0pt}\isactrlbold {\isasymnot}\isaconst{iChkD}\ \isabound{Chk}\ \isactrlbold v\isactrlsub {\isadigit{0}}\ \isaconst{cEq{\isadigit{0}}{\isadigit{1}}}{\isacharparenright}{\kern0pt}{\isacharparenright}{\kern0pt}{\isacharparenright}{\kern0pt}\ {\isasymand}\ {\isacharparenleft}{\kern0pt}{\isasymforall}\isabound{P}\ \isabound{c}{\isachardot}{\kern0pt}\ {\isacharparenleft}{\kern0pt}{\isasymemptyset}\ {\isasymturnstile}\ \isaconst{iChkD}\ \isabound{Chk}\ {\isacharparenleft}{\kern0pt}\isactrlbold n{\isasymlbrace}\isabound{P}{\isasymrbrace}{\isacharparenright}{\kern0pt}\ {\isacharparenleft}{\kern0pt}\isactrlbold n{\isasymlbrace}\isabound{c}{\isasymrbrace}{\isacharparenright}{\kern0pt}{\isacharparenright}{\kern0pt}\ {\isacharequal}{\kern0pt}\ \isaconst{prf{\isacharunderscore}{\kern0pt}derives{\isachardot}{\kern0pt}proves}\ {\isacharparenleft}{\kern0pt}\isaconst{sri{\isacharunderscore}{\kern0pt}host{\isachardot}{\kern0pt}sri{\isacharunderscore}{\kern0pt}derives}\ {\isacharbraceleft}{\kern0pt}{\isadigit{1}}{\isadigit{0}}{\isacharcomma}{\kern0pt}\ {\isadigit{1}}{\isadigit{1}}{\isacharbraceright}{\kern0pt}\ \isaconst{lvnAr}\ {\isacharparenleft}{\kern0pt}\isaconst{lvgAnte}\ \isaconst{sri{\isacharunderscore}{\kern0pt}cnfR}\ {\isacharparenleft}{\kern0pt}\isaconst{lvgKU}\ \isaconst{sri{\isacharunderscore}{\kern0pt}cnfR}{\isacharparenright}{\kern0pt}\ {\isacharparenleft}{\kern0pt}\isaconst{lvgKH}\ \isaconst{sri{\isacharunderscore}{\kern0pt}cnfR}{\isacharparenright}{\kern0pt}{\isacharparenright}{\kern0pt}\ {\isacharparenleft}{\kern0pt}\isaconst{sri{\isacharunderscore}{\kern0pt}tab{\isachardot}{\kern0pt}sgf{\isacharunderscore}{\kern0pt}gfix}\ {\isacharbraceleft}{\kern0pt}{\isadigit{1}}{\isadigit{0}}{\isacharcomma}{\kern0pt}\ {\isadigit{1}}{\isadigit{1}}{\isacharbraceright}{\kern0pt}\ \isaconst{lvnAr}{\isacharparenright}{\kern0pt}\ {\isacharparenleft}{\kern0pt}\isaconst{lvgB}\ \isaconst{sri{\isacharunderscore}{\kern0pt}cnfR}\ {\isacharparenleft}{\kern0pt}\isaconst{veb{\isacharunderscore}{\kern0pt}code}\ {\isacharparenleft}{\kern0pt}\isaconst{VPhi}\ \isaconst{VZ}\ {\isacharparenleft}{\kern0pt}\isaconst{vfin}\ {\isadigit{1}}{\isacharparenright}{\kern0pt}\ \isaconst{VZ}{\isacharparenright}{\kern0pt}{\isacharparenright}{\kern0pt}{\isacharparenright}{\kern0pt}{\isacharparenright}{\kern0pt}\ \isabound{P}\ {\isasymemptyset}\ \isabound{c}{\isacharparenright}{\kern0pt}}%
}%
\SNIP{SIGA-Paper-Statements:thm:lcd-incl-le-0}{%
\isakeywordONE{thm}\isamarkupfalse%
\ lcd{\isacharunderscore}{\kern0pt}incl{\isacharunderscore}{\kern0pt}le%
\isanewline%
}%
\SNIP{SIGA-Paper-Statements:thm:lcd-incl-le-1}{%
\isa{\isavar{b}\ {\isacharequal}{\kern0pt}\ \isavar{c}\ {\isasymor}\ \isaconst{sri{\isacharunderscore}{\kern0pt}cnf{\isacharunderscore}{\kern0pt}lt}\ \isavar{b}\ \isavar{c}\ {\isasymLongrightarrow}\ {\isasymforall}\isabound{{\isasymGamma}}\ \isabound{{\isasymphi}}{\isachardot}{\kern0pt}\ \isaconst{prf{\isacharunderscore}{\kern0pt}derives{\isachardot}{\kern0pt}entails}\ {\isacharparenleft}{\kern0pt}\isaconst{sri{\isacharunderscore}{\kern0pt}host{\isachardot}{\kern0pt}sri{\isacharunderscore}{\kern0pt}derives}\ {\isacharbraceleft}{\kern0pt}{\isadigit{1}}{\isadigit{0}}{\isacharcomma}{\kern0pt}\ {\isadigit{1}}{\isadigit{1}}{\isacharbraceright}{\kern0pt}\ \isaconst{lvnAr}\ {\isacharparenleft}{\kern0pt}\isaconst{lvgAnte}\ \isaconst{sri{\isacharunderscore}{\kern0pt}cnfR}\ {\isacharparenleft}{\kern0pt}\isaconst{lvgKU}\ \isaconst{sri{\isacharunderscore}{\kern0pt}cnfR}{\isacharparenright}{\kern0pt}\ {\isacharparenleft}{\kern0pt}\isaconst{lvgKH}\ \isaconst{sri{\isacharunderscore}{\kern0pt}cnfR}{\isacharparenright}{\kern0pt}{\isacharparenright}{\kern0pt}\ {\isacharparenleft}{\kern0pt}\isaconst{sri{\isacharunderscore}{\kern0pt}tab{\isachardot}{\kern0pt}sgf{\isacharunderscore}{\kern0pt}gfix}\ {\isacharbraceleft}{\kern0pt}{\isadigit{1}}{\isadigit{0}}{\isacharcomma}{\kern0pt}\ {\isadigit{1}}{\isadigit{1}}{\isacharbraceright}{\kern0pt}\ \isaconst{lvnAr}{\isacharparenright}{\kern0pt}\ {\isacharparenleft}{\kern0pt}\isaconst{lvgB}\ \isaconst{sri{\isacharunderscore}{\kern0pt}cnfR}\ \isavar{b}{\isacharparenright}{\kern0pt}{\isacharparenright}{\kern0pt}\ \isabound{{\isasymGamma}}\ \isabound{{\isasymphi}}\ {\isasymlongrightarrow}\ \isaconst{prf{\isacharunderscore}{\kern0pt}derives{\isachardot}{\kern0pt}entails}\ {\isacharparenleft}{\kern0pt}\isaconst{sri{\isacharunderscore}{\kern0pt}host{\isachardot}{\kern0pt}sri{\isacharunderscore}{\kern0pt}derives}\ {\isacharbraceleft}{\kern0pt}{\isadigit{1}}{\isadigit{0}}{\isacharcomma}{\kern0pt}\ {\isadigit{1}}{\isadigit{1}}{\isacharbraceright}{\kern0pt}\ \isaconst{lvnAr}\ {\isacharparenleft}{\kern0pt}\isaconst{lvgAnte}\ \isaconst{sri{\isacharunderscore}{\kern0pt}cnfR}\ {\isacharparenleft}{\kern0pt}\isaconst{lvgKU}\ \isaconst{sri{\isacharunderscore}{\kern0pt}cnfR}{\isacharparenright}{\kern0pt}\ {\isacharparenleft}{\kern0pt}\isaconst{lvgKH}\ \isaconst{sri{\isacharunderscore}{\kern0pt}cnfR}{\isacharparenright}{\kern0pt}{\isacharparenright}{\kern0pt}\ {\isacharparenleft}{\kern0pt}\isaconst{sri{\isacharunderscore}{\kern0pt}tab{\isachardot}{\kern0pt}sgf{\isacharunderscore}{\kern0pt}gfix}\ {\isacharbraceleft}{\kern0pt}{\isadigit{1}}{\isadigit{0}}{\isacharcomma}{\kern0pt}\ {\isadigit{1}}{\isadigit{1}}{\isacharbraceright}{\kern0pt}\ \isaconst{lvnAr}{\isacharparenright}{\kern0pt}\ {\isacharparenleft}{\kern0pt}\isaconst{lvgB}\ \isaconst{sri{\isacharunderscore}{\kern0pt}cnfR}\ \isavar{c}{\isacharparenright}{\kern0pt}{\isacharparenright}{\kern0pt}\ \isabound{{\isasymGamma}}\ \isabound{{\isasymphi}}}%
}%
\SNIP{SIGA-Paper-Statements:thm:lcd-SinB-B-0}{%
\isakeywordONE{thm}\isamarkupfalse%
\ lcd{\isacharunderscore}{\kern0pt}SinB{\isacharunderscore}{\kern0pt}B%
\isanewline%
}%
\SNIP{SIGA-Paper-Statements:thm:lcd-SinB-B-1}{%
\isa{{\isasymlbrakk}\isavar{b}\ {\isacharequal}{\kern0pt}\ \isavar{c}\ {\isasymor}\ \isaconst{sri{\isacharunderscore}{\kern0pt}cnf{\isacharunderscore}{\kern0pt}lt}\ \isavar{b}\ \isavar{c}{\isacharsemicolon}{\kern0pt}\ \isaconst{wfcW}\ {\isacharparenleft}{\kern0pt}\isaconst{wftx}\ {\isacharbraceleft}{\kern0pt}{\isadigit{1}}{\isadigit{0}}{\isacharcomma}{\kern0pt}\ {\isadigit{1}}{\isadigit{1}}{\isacharbraceright}{\kern0pt}{\isacharparenright}{\kern0pt}\ \isavar{{\isasymGamma}}{\isasymrbrakk}\ {\isasymLongrightarrow}\ \isaconst{prf{\isacharunderscore}{\kern0pt}derives{\isachardot}{\kern0pt}entails}\ {\isacharparenleft}{\kern0pt}\isaconst{sri{\isacharunderscore}{\kern0pt}host{\isachardot}{\kern0pt}sri{\isacharunderscore}{\kern0pt}derives}\ {\isacharbraceleft}{\kern0pt}{\isadigit{1}}{\isadigit{0}}{\isacharcomma}{\kern0pt}\ {\isadigit{1}}{\isadigit{1}}{\isacharbraceright}{\kern0pt}\ \isaconst{lvnAr}\ {\isacharparenleft}{\kern0pt}\isaconst{lvgAnte}\ \isaconst{sri{\isacharunderscore}{\kern0pt}cnfR}\ {\isacharparenleft}{\kern0pt}\isaconst{lvgKU}\ \isaconst{sri{\isacharunderscore}{\kern0pt}cnfR}{\isacharparenright}{\kern0pt}\ {\isacharparenleft}{\kern0pt}\isaconst{lvgKH}\ \isaconst{sri{\isacharunderscore}{\kern0pt}cnfR}{\isacharparenright}{\kern0pt}{\isacharparenright}{\kern0pt}\ {\isacharparenleft}{\kern0pt}\isaconst{sri{\isacharunderscore}{\kern0pt}tab{\isachardot}{\kern0pt}sgf{\isacharunderscore}{\kern0pt}gfix}\ {\isacharbraceleft}{\kern0pt}{\isadigit{1}}{\isadigit{0}}{\isacharcomma}{\kern0pt}\ {\isadigit{1}}{\isadigit{1}}{\isacharbraceright}{\kern0pt}\ \isaconst{lvnAr}{\isacharparenright}{\kern0pt}\ {\isacharparenleft}{\kern0pt}\isaconst{lvgB}\ \isaconst{sri{\isacharunderscore}{\kern0pt}cnfR}\ \isavar{c}{\isacharparenright}{\kern0pt}{\isacharparenright}{\kern0pt}\ \isavar{{\isasymGamma}}\ {\isacharparenleft}{\kern0pt}\isaconst{lvw{\isacharunderscore}{\kern0pt}SinBSg}\ \isaconst{sri{\isacharunderscore}{\kern0pt}cnfR}\ \isavar{b}{\isacharparenright}{\kern0pt}}%
}%
\SNIP{SIGA-Paper-Statements:thm:lcd-SoutB-B-0}{%
\isakeywordONE{thm}\isamarkupfalse%
\ lcd{\isacharunderscore}{\kern0pt}SoutB{\isacharunderscore}{\kern0pt}B%
\isanewline%
}%
\SNIP{SIGA-Paper-Statements:thm:lcd-SoutB-B-1}{%
\isa{{\isasymlbrakk}\isavar{b}\ {\isacharequal}{\kern0pt}\ \isavar{c}\ {\isasymor}\ \isaconst{sri{\isacharunderscore}{\kern0pt}cnf{\isacharunderscore}{\kern0pt}lt}\ \isavar{b}\ \isavar{c}{\isacharsemicolon}{\kern0pt}\ \isaconst{wfcW}\ {\isacharparenleft}{\kern0pt}\isaconst{wftx}\ {\isacharbraceleft}{\kern0pt}{\isadigit{1}}{\isadigit{0}}{\isacharcomma}{\kern0pt}\ {\isadigit{1}}{\isadigit{1}}{\isacharbraceright}{\kern0pt}{\isacharparenright}{\kern0pt}\ \isavar{{\isasymGamma}}{\isasymrbrakk}\ {\isasymLongrightarrow}\ \isaconst{prf{\isacharunderscore}{\kern0pt}derives{\isachardot}{\kern0pt}entails}\ {\isacharparenleft}{\kern0pt}\isaconst{sri{\isacharunderscore}{\kern0pt}host{\isachardot}{\kern0pt}sri{\isacharunderscore}{\kern0pt}derives}\ {\isacharbraceleft}{\kern0pt}{\isadigit{1}}{\isadigit{0}}{\isacharcomma}{\kern0pt}\ {\isadigit{1}}{\isadigit{1}}{\isacharbraceright}{\kern0pt}\ \isaconst{lvnAr}\ {\isacharparenleft}{\kern0pt}\isaconst{lvgAnte}\ \isaconst{sri{\isacharunderscore}{\kern0pt}cnfR}\ {\isacharparenleft}{\kern0pt}\isaconst{lvgKU}\ \isaconst{sri{\isacharunderscore}{\kern0pt}cnfR}{\isacharparenright}{\kern0pt}\ {\isacharparenleft}{\kern0pt}\isaconst{lvgKH}\ \isaconst{sri{\isacharunderscore}{\kern0pt}cnfR}{\isacharparenright}{\kern0pt}{\isacharparenright}{\kern0pt}\ {\isacharparenleft}{\kern0pt}\isaconst{sri{\isacharunderscore}{\kern0pt}tab{\isachardot}{\kern0pt}sgf{\isacharunderscore}{\kern0pt}gfix}\ {\isacharbraceleft}{\kern0pt}{\isadigit{1}}{\isadigit{0}}{\isacharcomma}{\kern0pt}\ {\isadigit{1}}{\isadigit{1}}{\isacharbraceright}{\kern0pt}\ \isaconst{lvnAr}{\isacharparenright}{\kern0pt}\ {\isacharparenleft}{\kern0pt}\isaconst{lvgB}\ \isaconst{sri{\isacharunderscore}{\kern0pt}cnfR}\ \isavar{c}{\isacharparenright}{\kern0pt}{\isacharparenright}{\kern0pt}\ \isavar{{\isasymGamma}}\ {\isacharparenleft}{\kern0pt}\isaconst{lvw{\isacharunderscore}{\kern0pt}SoutBSg}\ \isaconst{sri{\isacharunderscore}{\kern0pt}cnfR}\ \isavar{b}{\isacharparenright}{\kern0pt}}%
}%
\SNIP{SIGA-Paper-Statements:thm:lcd-fire-om1-0}{%
\isakeywordONE{thm}\isamarkupfalse%
\ lcd{\isacharunderscore}{\kern0pt}fire{\isacharunderscore}{\kern0pt}om{\isadigit{1}}%
\isanewline%
}%
\SNIP{SIGA-Paper-Statements:thm:lcd-fire-om1-1}{%
\isa{\isaconst{prf{\isacharunderscore}{\kern0pt}derives{\isachardot}{\kern0pt}entails}\ {\isacharparenleft}{\kern0pt}\isaconst{sri{\isacharunderscore}{\kern0pt}host{\isachardot}{\kern0pt}sri{\isacharunderscore}{\kern0pt}derives}\ {\isacharbraceleft}{\kern0pt}{\isadigit{1}}{\isadigit{0}}{\isacharcomma}{\kern0pt}\ {\isadigit{1}}{\isadigit{1}}{\isacharbraceright}{\kern0pt}\ \isaconst{lvnAr}\ {\isacharparenleft}{\kern0pt}\isaconst{lvgAnte}\ \isaconst{sri{\isacharunderscore}{\kern0pt}cnfR}\ {\isacharparenleft}{\kern0pt}\isaconst{lvgKU}\ \isaconst{sri{\isacharunderscore}{\kern0pt}cnfR}{\isacharparenright}{\kern0pt}\ {\isacharparenleft}{\kern0pt}\isaconst{lvgKH}\ \isaconst{sri{\isacharunderscore}{\kern0pt}cnfR}{\isacharparenright}{\kern0pt}{\isacharparenright}{\kern0pt}\ {\isacharparenleft}{\kern0pt}\isaconst{sri{\isacharunderscore}{\kern0pt}tab{\isachardot}{\kern0pt}sgf{\isacharunderscore}{\kern0pt}gfix}\ {\isacharbraceleft}{\kern0pt}{\isadigit{1}}{\isadigit{0}}{\isacharcomma}{\kern0pt}\ {\isadigit{1}}{\isadigit{1}}{\isacharbraceright}{\kern0pt}\ \isaconst{lvnAr}{\isacharparenright}{\kern0pt}\ {\isacharparenleft}{\kern0pt}\isaconst{lvgB}\ \isaconst{sri{\isacharunderscore}{\kern0pt}cnfR}\ {\isacharparenleft}{\kern0pt}\isaconst{veb{\isacharunderscore}{\kern0pt}code}\ {\isacharparenleft}{\kern0pt}\isaconst{VPhi}\ \isaconst{VZ}\ {\isacharparenleft}{\kern0pt}\isaconst{vfin}\ {\isadigit{1}}{\isacharparenright}{\kern0pt}\ {\isacharparenleft}{\kern0pt}\isaconst{vfin}\ {\isadigit{1}}{\isacharparenright}{\kern0pt}{\isacharparenright}{\kern0pt}{\isacharparenright}{\kern0pt}{\isacharparenright}{\kern0pt}{\isacharparenright}{\kern0pt}\ {\isasymemptyset}\ {\isacharparenleft}{\kern0pt}\isaconst{sri{\isacharunderscore}{\kern0pt}tab{\isachardot}{\kern0pt}sri{\isacharunderscore}{\kern0pt}F}\ {\isadigit{1}}{\isadigit{0}}\ {\isacharbrackleft}{\kern0pt}\isactrlbold n\isaconst{veb{\isacharunderscore}{\kern0pt}code}\ {\isacharparenleft}{\kern0pt}\isaconst{VPhi}\ \isaconst{VZ}\ {\isacharparenleft}{\kern0pt}\isaconst{vfin}\ {\isadigit{1}}{\isacharparenright}{\kern0pt}\ \isaconst{VZ}{\isacharparenright}{\kern0pt}{\isacharcomma}{\kern0pt}\ \isactrlbold {\isadigit{0}}{\isacharbrackright}{\kern0pt}\ {\isacharparenleft}{\kern0pt}\isactrlbold {\isadigit{0}}\ \isactrlbold {\isacharequal}{\kern0pt}\ \isactrlbold {\isadigit{0}}{\isacharparenright}{\kern0pt}{\isacharparenright}{\kern0pt}}%
}%
\SNIP{SIGA-Paper-Statements:thm:lcd-om-no-bnd-0}{%
\isakeywordONE{thm}\isamarkupfalse%
\ lcd{\isacharunderscore}{\kern0pt}om{\isacharunderscore}{\kern0pt}no{\isacharunderscore}{\kern0pt}bnd%
\isanewline%
}%
\SNIP{SIGA-Paper-Statements:thm:lcd-om-no-bnd-1}{%
\isa{{\isasymlbrakk}\isaconst{prf{\isacharunderscore}{\kern0pt}derives{\isachardot}{\kern0pt}valid}\ {\isacharparenleft}{\kern0pt}\isaconst{sri{\isacharunderscore}{\kern0pt}host{\isachardot}{\kern0pt}sri{\isacharunderscore}{\kern0pt}derives}\ {\isacharbraceleft}{\kern0pt}{\isadigit{1}}{\isadigit{0}}{\isacharcomma}{\kern0pt}\ {\isadigit{1}}{\isadigit{1}}{\isacharbraceright}{\kern0pt}\ \isaconst{lvnAr}\ {\isacharparenleft}{\kern0pt}\isaconst{lvgAnte}\ \isaconst{sri{\isacharunderscore}{\kern0pt}cnfR}\ {\isacharparenleft}{\kern0pt}\isaconst{lvgKU}\ \isaconst{sri{\isacharunderscore}{\kern0pt}cnfR}{\isacharparenright}{\kern0pt}\ {\isacharparenleft}{\kern0pt}\isaconst{lvgKH}\ \isaconst{sri{\isacharunderscore}{\kern0pt}cnfR}{\isacharparenright}{\kern0pt}{\isacharparenright}{\kern0pt}\ {\isacharparenleft}{\kern0pt}\isaconst{sri{\isacharunderscore}{\kern0pt}tab{\isachardot}{\kern0pt}sgf{\isacharunderscore}{\kern0pt}gfix}\ {\isacharbraceleft}{\kern0pt}{\isadigit{1}}{\isadigit{0}}{\isacharcomma}{\kern0pt}\ {\isadigit{1}}{\isadigit{1}}{\isacharbraceright}{\kern0pt}\ \isaconst{lvnAr}{\isacharparenright}{\kern0pt}\ {\isacharparenleft}{\kern0pt}\isaconst{lvgB}\ \isaconst{sri{\isacharunderscore}{\kern0pt}cnfR}\ {\isacharparenleft}{\kern0pt}\isaconst{veb{\isacharunderscore}{\kern0pt}code}\ {\isacharparenleft}{\kern0pt}\isaconst{VPhi}\ \isaconst{VZ}\ {\isacharparenleft}{\kern0pt}\isaconst{vfin}\ {\isadigit{1}}{\isacharparenright}{\kern0pt}\ \isaconst{VZ}{\isacharparenright}{\kern0pt}{\isacharparenright}{\kern0pt}{\isacharparenright}{\kern0pt}{\isacharparenright}{\kern0pt}\ \isavar{P}{\isacharsemicolon}{\kern0pt}\ \isavar{k}\ {\isasymin}\ {\isacharbraceleft}{\kern0pt}{\isadigit{1}}{\isadigit{0}}{\isacharcomma}{\kern0pt}\ {\isadigit{1}}{\isadigit{1}}{\isacharbraceright}{\kern0pt}{\isasymrbrakk}\ {\isasymLongrightarrow}\ {\isasymnot}\ {\isacharparenleft}{\kern0pt}{\isasymforall}\isabound{{\isasymphi}}{\isasymin}\isaconst{set}\ {\isacharparenleft}{\kern0pt}\isaconst{lvgB}\ \isaconst{sri{\isacharunderscore}{\kern0pt}cnfR}\ {\isacharparenleft}{\kern0pt}\isaconst{veb{\isacharunderscore}{\kern0pt}code}\ {\isacharparenleft}{\kern0pt}\isaconst{VPhi}\ \isaconst{VZ}\ {\isacharparenleft}{\kern0pt}\isaconst{vfin}\ {\isadigit{1}}{\isacharparenright}{\kern0pt}\ \isaconst{VZ}{\isacharparenright}{\kern0pt}{\isacharparenright}{\kern0pt}\ \isavar{k}\ {\isacharparenleft}{\kern0pt}\isactrlbold n\isaconst{veb{\isacharunderscore}{\kern0pt}code}\ {\isacharparenleft}{\kern0pt}\isaconst{VPhi}\ \isaconst{VZ}\ {\isacharparenleft}{\kern0pt}\isaconst{vfin}\ {\isadigit{1}}{\isacharparenright}{\kern0pt}\ \isaconst{VZ}{\isacharparenright}{\kern0pt}\ {\isacharhash}{\kern0pt}\ \isavar{vs}{\isacharparenright}{\kern0pt}{\isacharparenright}{\kern0pt}{\isachardot}{\kern0pt}\ \isavar{P}\ {\isasymC}{\isasymlbrakk}{\isasymemptyset}\ {\isasymturnstile}\ \isabound{{\isasymphi}}{\isasymrbrakk}{\isacharparenright}{\kern0pt}}%
}%
\SNIP{SIGA-Paper-Statements:thm:lcd-om-neg-bnd-0}{%
\isakeywordONE{thm}\isamarkupfalse%
\ lcd{\isacharunderscore}{\kern0pt}om{\isacharunderscore}{\kern0pt}neg{\isacharunderscore}{\kern0pt}bnd%
\isanewline%
}%
\SNIP{SIGA-Paper-Statements:thm:lcd-om-neg-bnd-1}{%
\isa{\isaconst{prf{\isacharunderscore}{\kern0pt}derives{\isachardot}{\kern0pt}entails}\ {\isacharparenleft}{\kern0pt}\isaconst{sri{\isacharunderscore}{\kern0pt}host{\isachardot}{\kern0pt}sri{\isacharunderscore}{\kern0pt}derives}\ {\isacharbraceleft}{\kern0pt}{\isadigit{1}}{\isadigit{0}}{\isacharcomma}{\kern0pt}\ {\isadigit{1}}{\isadigit{1}}{\isacharbraceright}{\kern0pt}\ \isaconst{lvnAr}\ {\isacharparenleft}{\kern0pt}\isaconst{lvgAnte}\ \isaconst{sri{\isacharunderscore}{\kern0pt}cnfR}\ {\isacharparenleft}{\kern0pt}\isaconst{lvgKU}\ \isaconst{sri{\isacharunderscore}{\kern0pt}cnfR}{\isacharparenright}{\kern0pt}\ {\isacharparenleft}{\kern0pt}\isaconst{lvgKH}\ \isaconst{sri{\isacharunderscore}{\kern0pt}cnfR}{\isacharparenright}{\kern0pt}{\isacharparenright}{\kern0pt}\ {\isacharparenleft}{\kern0pt}\isaconst{sri{\isacharunderscore}{\kern0pt}tab{\isachardot}{\kern0pt}sgf{\isacharunderscore}{\kern0pt}gfix}\ {\isacharbraceleft}{\kern0pt}{\isadigit{1}}{\isadigit{0}}{\isacharcomma}{\kern0pt}\ {\isadigit{1}}{\isadigit{1}}{\isacharbraceright}{\kern0pt}\ \isaconst{lvnAr}{\isacharparenright}{\kern0pt}\ {\isacharparenleft}{\kern0pt}\isaconst{lvgB}\ \isaconst{sri{\isacharunderscore}{\kern0pt}cnfR}\ {\isacharparenleft}{\kern0pt}\isaconst{veb{\isacharunderscore}{\kern0pt}code}\ {\isacharparenleft}{\kern0pt}\isaconst{VPhi}\ \isaconst{VZ}\ {\isacharparenleft}{\kern0pt}\isaconst{vfin}\ {\isadigit{1}}{\isacharparenright}{\kern0pt}\ \isaconst{VZ}{\isacharparenright}{\kern0pt}{\isacharparenright}{\kern0pt}{\isacharparenright}{\kern0pt}{\isacharparenright}{\kern0pt}\ \isavar{{\isasymGamma}}\ {\isacharparenleft}{\kern0pt}\isactrlbold {\isasymnot}\isaconst{sri{\isacharunderscore}{\kern0pt}cnfR}\ \isactrlbold {\isasymcdot}\ {\isacharparenleft}{\kern0pt}\isactrlbold n\isaconst{veb{\isacharunderscore}{\kern0pt}code}\ {\isacharparenleft}{\kern0pt}\isaconst{VPhi}\ \isaconst{VZ}\ {\isacharparenleft}{\kern0pt}\isaconst{vfin}\ {\isadigit{1}}{\isacharparenright}{\kern0pt}\ \isaconst{VZ}{\isacharparenright}{\kern0pt}{\isacharparenright}{\kern0pt}\ \isactrlbold {\isasymcdot}\ {\isacharparenleft}{\kern0pt}\isactrlbold n\isaconst{veb{\isacharunderscore}{\kern0pt}code}\ {\isacharparenleft}{\kern0pt}\isaconst{VPhi}\ \isaconst{VZ}\ {\isacharparenleft}{\kern0pt}\isaconst{vfin}\ {\isadigit{1}}{\isacharparenright}{\kern0pt}\ \isaconst{VZ}{\isacharparenright}{\kern0pt}{\isacharparenright}{\kern0pt}{\isacharparenright}{\kern0pt}}%
}%
\SNIP{SIGA-Paper-Statements:thm:lcd-two-noncode-0}{%
\isakeywordONE{thm}\isamarkupfalse%
\ lcd{\isacharunderscore}{\kern0pt}two{\isacharunderscore}{\kern0pt}noncode%
\isanewline%
}%
\SNIP{SIGA-Paper-Statements:thm:lcd-two-noncode-1}{%
\isa{\isaconst{pr{\isadigit{2}}fi}\ \isaconst{isCNFIdx}\ {\isadigit{0}}\ {\isadigit{2}}\ {\isacharequal}{\kern0pt}\ {\isadigit{0}}}%
}%
\SNIP{SIGA-Paper-Statements:thm:lcd-two-nothing-below-0}{%
\isakeywordONE{thm}\isamarkupfalse%
\ lcd{\isacharunderscore}{\kern0pt}two{\isacharunderscore}{\kern0pt}nothing{\isacharunderscore}{\kern0pt}below%
\isanewline%
}%
\SNIP{SIGA-Paper-Statements:thm:lcd-two-nothing-below-1}{%
\isa{{\isasymnot}\ \isaconst{sri{\isacharunderscore}{\kern0pt}cnf{\isacharunderscore}{\kern0pt}lt}\ \isavar{u}\ {\isadigit{2}}}%
}%
\SNIP{SIGA-Paper-Statements:thm:lnp-inv-1om-0}{%
\isakeywordONE{thm}\isamarkupfalse%
\ lnp{\isacharunderscore}{\kern0pt}inv{\isacharunderscore}{\kern0pt}{\isadigit{1}}om%
\isanewline%
}%
\SNIP{SIGA-Paper-Statements:thm:lnp-inv-1om-1}{%
\isa{\isaconst{pr{\isadigit{2}}fi}\ \isaconst{isCNFIdx}\ {\isadigit{0}}\ {\isacharparenleft}{\kern0pt}\isaconst{veb{\isacharunderscore}{\kern0pt}code}\ {\isacharparenleft}{\kern0pt}\isaconst{VPhi}\ \isaconst{VZ}\ \isaconst{VZ}\ {\isacharparenleft}{\kern0pt}\isaconst{VPhi}\ \isaconst{VZ}\ {\isacharparenleft}{\kern0pt}\isaconst{vfin}\ {\isadigit{1}}{\isacharparenright}{\kern0pt}\ \isaconst{VZ}{\isacharparenright}{\kern0pt}{\isacharparenright}{\kern0pt}{\isacharparenright}{\kern0pt}\ {\isacharequal}{\kern0pt}\ {\isadigit{0}}}%
}%
\SNIP{SIGA-Paper-Statements:context:lvg-0}{%
\isakeywordONE{context}\isamarkupfalse%
\ lvg%
}%
\SNIP{SIGA-Paper-Statements:thm:lcx-cross-0}{%
\isakeywordONE{thm}\isamarkupfalse%
\ lcx{\isacharunderscore}{\kern0pt}cross%
\isanewline%
}%
\SNIP{SIGA-Paper-Statements:thm:lcx-cross-1}{%
\isa{{\isasymlbrakk}\isaconst{lvgAccLaw}\ \isafree{Rv}{\isacharsemicolon}{\kern0pt}\ \isaconst{lvgb}\ \isafree{Rv}\ \isafree{Ltv}{\isacharsemicolon}{\kern0pt}\ \isafree{Ltv}\ \isavar{a}\ \isavar{c}{\isasymrbrakk}\ {\isasymLongrightarrow}\ \isaconst{prf{\isacharunderscore}{\kern0pt}derives{\isachardot}{\kern0pt}entails}\ {\isacharparenleft}{\kern0pt}\isaconst{sri{\isacharunderscore}{\kern0pt}host{\isachardot}{\kern0pt}sri{\isacharunderscore}{\kern0pt}derives}\ {\isacharbraceleft}{\kern0pt}{\isadigit{1}}{\isadigit{0}}{\isacharcomma}{\kern0pt}\ {\isadigit{1}}{\isadigit{1}}{\isacharbraceright}{\kern0pt}\ \isaconst{lvnAr}\ {\isacharparenleft}{\kern0pt}\isaconst{lvgAnte}\ \isafree{Rv}\ {\isacharparenleft}{\kern0pt}\isaconst{lvgKU}\ \isafree{Rv}{\isacharparenright}{\kern0pt}\ {\isacharparenleft}{\kern0pt}\isaconst{lvgKH}\ \isafree{Rv}{\isacharparenright}{\kern0pt}{\isacharparenright}{\kern0pt}\ {\isacharparenleft}{\kern0pt}\isaconst{sri{\isacharunderscore}{\kern0pt}tab{\isachardot}{\kern0pt}sgf{\isacharunderscore}{\kern0pt}gfix}\ {\isacharbraceleft}{\kern0pt}{\isadigit{1}}{\isadigit{0}}{\isacharcomma}{\kern0pt}\ {\isadigit{1}}{\isadigit{1}}{\isacharbraceright}{\kern0pt}\ \isaconst{lvnAr}{\isacharparenright}{\kern0pt}\ {\isacharparenleft}{\kern0pt}\isaconst{lvgB}\ \isafree{Rv}\ \isavar{c}{\isacharparenright}{\kern0pt}{\isacharparenright}{\kern0pt}\ {\isasymemptyset}\ {\isacharparenleft}{\kern0pt}\isaconst{lvgCon}\ \isafree{Rv}\ \isavar{a}{\isacharparenright}{\kern0pt}}%
}%
\SNIP{SIGA-Paper-Statements:thm:lcx-Con-0}{%
\isakeywordONE{thm}\isamarkupfalse%
\ lcx{\isacharunderscore}{\kern0pt}Con%
\isanewline%
}%
\SNIP{SIGA-Paper-Statements:thm:lcx-Con-1}{%
\isa{{\isasymlbrakk}\isaconst{lvgAccLaw}\ \isafree{Rv}{\isacharsemicolon}{\kern0pt}\ \isaconst{lvgb}\ \isafree{Rv}\ \isafree{Ltv}{\isacharsemicolon}{\kern0pt}\ \isaconst{lvgOK}\ \isafree{Rv}\ \isavar{bd}\ \isavar{a}{\isacharsemicolon}{\kern0pt}\ {\isasymforall}\isabound{{\isasymGamma}}\ \isabound{k}\ \isabound{vs}{\isachardot}{\kern0pt}\ \isabound{k}\ {\isasymin}\ {\isacharbraceleft}{\kern0pt}{\isadigit{1}}{\isadigit{0}}{\isacharcomma}{\kern0pt}\ {\isadigit{1}}{\isadigit{1}}{\isacharbraceright}{\kern0pt}\ {\isasymlongrightarrow}\ {\isacharparenleft}{\kern0pt}{\isasymforall}\isabound{{\isasymphi}}{\isasymin}\isaconst{set}\ {\isacharparenleft}{\kern0pt}\isavar{bd}\ \isabound{k}\ {\isacharparenleft}{\kern0pt}\isactrlbold n\isavar{a}\ {\isacharhash}{\kern0pt}\ \isabound{vs}{\isacharparenright}{\kern0pt}{\isacharparenright}{\kern0pt}{\isachardot}{\kern0pt}\ \isaconst{prf{\isacharunderscore}{\kern0pt}derives{\isachardot}{\kern0pt}entails}\ {\isacharparenleft}{\kern0pt}\isaconst{sri{\isacharunderscore}{\kern0pt}host{\isachardot}{\kern0pt}sri{\isacharunderscore}{\kern0pt}derives}\ {\isacharbraceleft}{\kern0pt}{\isadigit{1}}{\isadigit{0}}{\isacharcomma}{\kern0pt}\ {\isadigit{1}}{\isadigit{1}}{\isacharbraceright}{\kern0pt}\ \isaconst{lvnAr}\ {\isacharparenleft}{\kern0pt}\isaconst{lvgAnte}\ \isafree{Rv}\ {\isacharparenleft}{\kern0pt}\isaconst{lvgKU}\ \isafree{Rv}{\isacharparenright}{\kern0pt}\ {\isacharparenleft}{\kern0pt}\isaconst{lvgKH}\ \isafree{Rv}{\isacharparenright}{\kern0pt}{\isacharparenright}{\kern0pt}\ {\isacharparenleft}{\kern0pt}\isaconst{sri{\isacharunderscore}{\kern0pt}tab{\isachardot}{\kern0pt}sgf{\isacharunderscore}{\kern0pt}gfix}\ {\isacharbraceleft}{\kern0pt}{\isadigit{1}}{\isadigit{0}}{\isacharcomma}{\kern0pt}\ {\isadigit{1}}{\isadigit{1}}{\isacharbraceright}{\kern0pt}\ \isaconst{lvnAr}{\isacharparenright}{\kern0pt}\ \isavar{bd}{\isacharparenright}{\kern0pt}\ \isabound{{\isasymGamma}}\ \isabound{{\isasymphi}}{\isacharparenright}{\kern0pt}{\isasymrbrakk}\ {\isasymLongrightarrow}\ \isaconst{prf{\isacharunderscore}{\kern0pt}derives{\isachardot}{\kern0pt}entails}\ {\isacharparenleft}{\kern0pt}\isaconst{sri{\isacharunderscore}{\kern0pt}host{\isachardot}{\kern0pt}sri{\isacharunderscore}{\kern0pt}derives}\ {\isacharbraceleft}{\kern0pt}{\isadigit{1}}{\isadigit{0}}{\isacharcomma}{\kern0pt}\ {\isadigit{1}}{\isadigit{1}}{\isacharbraceright}{\kern0pt}\ \isaconst{lvnAr}\ {\isacharparenleft}{\kern0pt}\isaconst{lvgAnte}\ \isafree{Rv}\ {\isacharparenleft}{\kern0pt}\isaconst{lvgKU}\ \isafree{Rv}{\isacharparenright}{\kern0pt}\ {\isacharparenleft}{\kern0pt}\isaconst{lvgKH}\ \isafree{Rv}{\isacharparenright}{\kern0pt}{\isacharparenright}{\kern0pt}\ {\isacharparenleft}{\kern0pt}\isaconst{sri{\isacharunderscore}{\kern0pt}tab{\isachardot}{\kern0pt}sgf{\isacharunderscore}{\kern0pt}gfix}\ {\isacharbraceleft}{\kern0pt}{\isadigit{1}}{\isadigit{0}}{\isacharcomma}{\kern0pt}\ {\isadigit{1}}{\isadigit{1}}{\isacharbraceright}{\kern0pt}\ \isaconst{lvnAr}{\isacharparenright}{\kern0pt}\ \isavar{bd}{\isacharparenright}{\kern0pt}\ {\isasymemptyset}\ {\isacharparenleft}{\kern0pt}\isaconst{lvgCon}\ \isafree{Rv}\ \isavar{a}{\isacharparenright}{\kern0pt}}%
}%
\SNIP{SIGA-Paper-Statements:context:lvg0-0}{%
\isakeywordONE{context}\isamarkupfalse%
\ lvg{\isadigit{0}}%
}%
\SNIP{SIGA-Paper-Statements:thm:lcx-cross-not-0}{%
\isakeywordONE{thm}\isamarkupfalse%
\ lcx{\isacharunderscore}{\kern0pt}cross{\isacharunderscore}{\kern0pt}not%
\isanewline%
}%
\SNIP{SIGA-Paper-Statements:thm:lcx-cross-not-1}{%
\isa{{\isasymlbrakk}\isaconst{sri{\isacharunderscore}{\kern0pt}ordv}\ {\isacharparenleft}{\kern0pt}{\isasymlambda}{\isacharunderscore}{\kern0pt}{\isachardot}{\kern0pt}\ \isafree{Ltv}{\isacharparenright}{\kern0pt}\ {\isacharparenleft}{\kern0pt}{\isasymlambda}{\isacharunderscore}{\kern0pt}{\isachardot}{\kern0pt}\ \isafree{Rv}{\isacharparenright}{\kern0pt}{\isacharsemicolon}{\kern0pt}\ {\isasymAnd}\isabound{{\isasymGamma}}\ \isabound{u}{\isachardot}{\kern0pt}\ {\isasymlbrakk}\isabound{{\isasymGamma}}\ {\isasymturnstile}\ \isabound{u}\ \isactrlbold N{\isacharsemicolon}{\kern0pt}\ \isabound{{\isasymGamma}}\ {\isasymturnstile}\ \isafree{Rv}\ \isactrlbold {\isasymcdot}\ \isabound{u}\ \isactrlbold {\isasymcdot}\ {\isacharparenleft}{\kern0pt}\isactrlbold n\isavar{b}{\isacharparenright}{\kern0pt}{\isasymrbrakk}\ {\isasymLongrightarrow}\ \isabound{{\isasymGamma}}\ {\isasymturnstile}\ \isafree{Rv}\ \isactrlbold {\isasymcdot}\ \isabound{u}\ \isactrlbold {\isasymcdot}\ {\isacharparenleft}{\kern0pt}\isactrlbold n\isavar{a}{\isacharparenright}{\kern0pt}{\isasymrbrakk}\ {\isasymLongrightarrow}\ {\isasymnot}\ \isaconst{prf{\isacharunderscore}{\kern0pt}derives{\isachardot}{\kern0pt}entails}\ {\isacharparenleft}{\kern0pt}\isaconst{sri{\isacharunderscore}{\kern0pt}host{\isachardot}{\kern0pt}sri{\isacharunderscore}{\kern0pt}derives}\ {\isacharbraceleft}{\kern0pt}{\isadigit{1}}{\isadigit{0}}{\isacharcomma}{\kern0pt}\ {\isadigit{1}}{\isadigit{1}}{\isacharbraceright}{\kern0pt}\ \isaconst{lvnAr}\ {\isacharparenleft}{\kern0pt}\isaconst{lvgAnte}\ \isafree{Rv}\ {\isacharparenleft}{\kern0pt}\isaconst{lvgKU}\ \isafree{Rv}{\isacharparenright}{\kern0pt}\ {\isacharparenleft}{\kern0pt}\isaconst{lvgKH}\ \isafree{Rv}{\isacharparenright}{\kern0pt}{\isacharparenright}{\kern0pt}\ {\isacharparenleft}{\kern0pt}\isaconst{sri{\isacharunderscore}{\kern0pt}tab{\isachardot}{\kern0pt}sgf{\isacharunderscore}{\kern0pt}gfix}\ {\isacharbraceleft}{\kern0pt}{\isadigit{1}}{\isadigit{0}}{\isacharcomma}{\kern0pt}\ {\isadigit{1}}{\isadigit{1}}{\isacharbraceright}{\kern0pt}\ \isaconst{lvnAr}{\isacharparenright}{\kern0pt}\ {\isacharparenleft}{\kern0pt}\isaconst{lvgB}\ \isafree{Rv}\ \isavar{b}{\isacharparenright}{\kern0pt}{\isacharparenright}{\kern0pt}\ {\isasymemptyset}\ {\isacharparenleft}{\kern0pt}\isaconst{lvgCon}\ \isafree{Rv}\ \isavar{a}{\isacharparenright}{\kern0pt}}%
}%
\SNIP{SIGA-Paper-Statements:thm:lcx-incl-0}{%
\isakeywordONE{thm}\isamarkupfalse%
\ lcx{\isacharunderscore}{\kern0pt}incl%
\isanewline%
}%
\SNIP{SIGA-Paper-Statements:thm:lcx-incl-1}{%
\isa{{\isasymlbrakk}\isaconst{lvgOK}\ \isafree{Rv}\ \isavar{bd}\ \isavar{b}{\isacharsemicolon}{\kern0pt}\ \isaconst{wfcW}\ {\isacharparenleft}{\kern0pt}\isaconst{wftx}\ {\isacharbraceleft}{\kern0pt}{\isadigit{1}}{\isadigit{0}}{\isacharcomma}{\kern0pt}\ {\isadigit{1}}{\isadigit{1}}{\isacharbraceright}{\kern0pt}{\isacharparenright}{\kern0pt}\ \isavar{{\isasymGamma}}{\isacharsemicolon}{\kern0pt}\ \isaconst{prf{\isacharunderscore}{\kern0pt}derives{\isachardot}{\kern0pt}entails}\ {\isacharparenleft}{\kern0pt}\isaconst{sri{\isacharunderscore}{\kern0pt}host{\isachardot}{\kern0pt}sri{\isacharunderscore}{\kern0pt}derives}\ {\isacharbraceleft}{\kern0pt}{\isadigit{1}}{\isadigit{0}}{\isacharcomma}{\kern0pt}\ {\isadigit{1}}{\isadigit{1}}{\isacharbraceright}{\kern0pt}\ \isaconst{lvnAr}\ {\isacharparenleft}{\kern0pt}\isaconst{lvgAnte}\ \isafree{Rv}\ {\isacharparenleft}{\kern0pt}\isaconst{lvgKU}\ \isafree{Rv}{\isacharparenright}{\kern0pt}\ {\isacharparenleft}{\kern0pt}\isaconst{lvgKH}\ \isafree{Rv}{\isacharparenright}{\kern0pt}{\isacharparenright}{\kern0pt}\ {\isacharparenleft}{\kern0pt}\isaconst{sri{\isacharunderscore}{\kern0pt}tab{\isachardot}{\kern0pt}sgf{\isacharunderscore}{\kern0pt}gfix}\ {\isacharbraceleft}{\kern0pt}{\isadigit{1}}{\isadigit{0}}{\isacharcomma}{\kern0pt}\ {\isadigit{1}}{\isadigit{1}}{\isacharbraceright}{\kern0pt}\ \isaconst{lvnAr}{\isacharparenright}{\kern0pt}\ \isavar{bd}{\isacharparenright}{\kern0pt}\ \isavar{{\isasymGamma}}\ {\isacharparenleft}{\kern0pt}\isavar{y}\ \isactrlbold N{\isacharparenright}{\kern0pt}{\isacharsemicolon}{\kern0pt}\ \isaconst{prf{\isacharunderscore}{\kern0pt}derives{\isachardot}{\kern0pt}entails}\ {\isacharparenleft}{\kern0pt}\isaconst{sri{\isacharunderscore}{\kern0pt}host{\isachardot}{\kern0pt}sri{\isacharunderscore}{\kern0pt}derives}\ {\isacharbraceleft}{\kern0pt}{\isadigit{1}}{\isadigit{0}}{\isacharcomma}{\kern0pt}\ {\isadigit{1}}{\isadigit{1}}{\isacharbraceright}{\kern0pt}\ \isaconst{lvnAr}\ {\isacharparenleft}{\kern0pt}\isaconst{lvgAnte}\ \isafree{Rv}\ {\isacharparenleft}{\kern0pt}\isaconst{lvgKU}\ \isafree{Rv}{\isacharparenright}{\kern0pt}\ {\isacharparenleft}{\kern0pt}\isaconst{lvgKH}\ \isafree{Rv}{\isacharparenright}{\kern0pt}{\isacharparenright}{\kern0pt}\ {\isacharparenleft}{\kern0pt}\isaconst{sri{\isacharunderscore}{\kern0pt}tab{\isachardot}{\kern0pt}sgf{\isacharunderscore}{\kern0pt}gfix}\ {\isacharbraceleft}{\kern0pt}{\isadigit{1}}{\isadigit{0}}{\isacharcomma}{\kern0pt}\ {\isadigit{1}}{\isadigit{1}}{\isacharbraceright}{\kern0pt}\ \isaconst{lvnAr}{\isacharparenright}{\kern0pt}\ \isavar{bd}{\isacharparenright}{\kern0pt}\ \isavar{{\isasymGamma}}\ {\isacharparenleft}{\kern0pt}\isafree{Rv}\ \isactrlbold {\isasymcdot}\ \isavar{y}\ \isactrlbold {\isasymcdot}\ {\isacharparenleft}{\kern0pt}\isactrlbold n\isavar{b}{\isacharparenright}{\kern0pt}{\isacharparenright}{\kern0pt}{\isacharsemicolon}{\kern0pt}\ \isaconst{prf{\isacharunderscore}{\kern0pt}derives{\isachardot}{\kern0pt}entails}\ {\isacharparenleft}{\kern0pt}\isaconst{sri{\isacharunderscore}{\kern0pt}host{\isachardot}{\kern0pt}sri{\isacharunderscore}{\kern0pt}derives}\ {\isacharbraceleft}{\kern0pt}{\isadigit{1}}{\isadigit{0}}{\isacharcomma}{\kern0pt}\ {\isadigit{1}}{\isadigit{1}}{\isacharbraceright}{\kern0pt}\ \isaconst{lvnAr}\ {\isacharparenleft}{\kern0pt}\isaconst{lvgAnte}\ \isafree{Rv}\ {\isacharparenleft}{\kern0pt}\isaconst{lvgKU}\ \isafree{Rv}{\isacharparenright}{\kern0pt}\ {\isacharparenleft}{\kern0pt}\isaconst{lvgKH}\ \isafree{Rv}{\isacharparenright}{\kern0pt}{\isacharparenright}{\kern0pt}\ {\isacharparenleft}{\kern0pt}\isaconst{sri{\isacharunderscore}{\kern0pt}tab{\isachardot}{\kern0pt}sgf{\isacharunderscore}{\kern0pt}gfix}\ {\isacharbraceleft}{\kern0pt}{\isadigit{1}}{\isadigit{0}}{\isacharcomma}{\kern0pt}\ {\isadigit{1}}{\isadigit{1}}{\isacharbraceright}{\kern0pt}\ \isaconst{lvnAr}{\isacharparenright}{\kern0pt}\ \isavar{bd}{\isacharparenright}{\kern0pt}\ \isavar{{\isasymGamma}}\ {\isacharparenleft}{\kern0pt}\isaconst{lvgTO}\ \isafree{Rv}\ {\isacharparenleft}{\kern0pt}\isaconst{lvgKU}\ \isafree{Rv}{\isacharparenright}{\kern0pt}\ {\isacharparenleft}{\kern0pt}\isaconst{lvgKH}\ \isafree{Rv}{\isacharparenright}{\kern0pt}\ \isavar{y}\ \isactrlbold {\isasymcdot}\ \isavar{j}{\isacharparenright}{\kern0pt}{\isacharsemicolon}{\kern0pt}\ \isaconst{prf{\isacharunderscore}{\kern0pt}derives{\isachardot}{\kern0pt}entails}\ {\isacharparenleft}{\kern0pt}\isaconst{sri{\isacharunderscore}{\kern0pt}host{\isachardot}{\kern0pt}sri{\isacharunderscore}{\kern0pt}derives}\ {\isacharbraceleft}{\kern0pt}{\isadigit{1}}{\isadigit{0}}{\isacharcomma}{\kern0pt}\ {\isadigit{1}}{\isadigit{1}}{\isacharbraceright}{\kern0pt}\ \isaconst{lvnAr}\ {\isacharparenleft}{\kern0pt}\isaconst{lvgAnte}\ \isafree{Rv}\ {\isacharparenleft}{\kern0pt}\isaconst{lvgKU}\ \isafree{Rv}{\isacharparenright}{\kern0pt}\ {\isacharparenleft}{\kern0pt}\isaconst{lvgKH}\ \isafree{Rv}{\isacharparenright}{\kern0pt}{\isacharparenright}{\kern0pt}\ {\isacharparenleft}{\kern0pt}\isaconst{sri{\isacharunderscore}{\kern0pt}tab{\isachardot}{\kern0pt}sgf{\isacharunderscore}{\kern0pt}gfix}\ {\isacharbraceleft}{\kern0pt}{\isadigit{1}}{\isadigit{0}}{\isacharcomma}{\kern0pt}\ {\isadigit{1}}{\isadigit{1}}{\isacharbraceright}{\kern0pt}\ \isaconst{lvnAr}{\isacharparenright}{\kern0pt}\ \isavar{bd}{\isacharparenright}{\kern0pt}\ \isavar{{\isasymGamma}}\ {\isacharparenleft}{\kern0pt}\isavar{j}\ \isactrlbold N{\isacharparenright}{\kern0pt}{\isacharsemicolon}{\kern0pt}\ \isaconst{wft}\ \isavar{j}{\isasymrbrakk}\ {\isasymLongrightarrow}\ \isaconst{prf{\isacharunderscore}{\kern0pt}derives{\isachardot}{\kern0pt}entails}\ {\isacharparenleft}{\kern0pt}\isaconst{sri{\isacharunderscore}{\kern0pt}host{\isachardot}{\kern0pt}sri{\isacharunderscore}{\kern0pt}derives}\ {\isacharbraceleft}{\kern0pt}{\isadigit{1}}{\isadigit{0}}{\isacharcomma}{\kern0pt}\ {\isadigit{1}}{\isadigit{1}}{\isacharbraceright}{\kern0pt}\ \isaconst{lvnAr}\ {\isacharparenleft}{\kern0pt}\isaconst{lvgAnte}\ \isafree{Rv}\ {\isacharparenleft}{\kern0pt}\isaconst{lvgKU}\ \isafree{Rv}{\isacharparenright}{\kern0pt}\ {\isacharparenleft}{\kern0pt}\isaconst{lvgKH}\ \isafree{Rv}{\isacharparenright}{\kern0pt}{\isacharparenright}{\kern0pt}\ {\isacharparenleft}{\kern0pt}\isaconst{sri{\isacharunderscore}{\kern0pt}tab{\isachardot}{\kern0pt}sgf{\isacharunderscore}{\kern0pt}gfix}\ {\isacharbraceleft}{\kern0pt}{\isadigit{1}}{\isadigit{0}}{\isacharcomma}{\kern0pt}\ {\isadigit{1}}{\isadigit{1}}{\isacharbraceright}{\kern0pt}\ \isaconst{lvnAr}{\isacharparenright}{\kern0pt}\ \isavar{bd}{\isacharparenright}{\kern0pt}\ \isavar{{\isasymGamma}}\ {\isacharparenleft}{\kern0pt}\isaconst{lvgT}\ \isafree{Rv}\ {\isacharparenleft}{\kern0pt}\isaconst{lvgKU}\ \isafree{Rv}{\isacharparenright}{\kern0pt}\ {\isacharparenleft}{\kern0pt}\isaconst{lvgKH}\ \isafree{Rv}{\isacharparenright}{\kern0pt}\ \isavar{b}\ \isactrlbold {\isasymcdot}\ \isavar{j}{\isacharparenright}{\kern0pt}}%
}%
\SNIP{SIGA-Paper-Statements:thm:lcx-incl-NI-0}{%
\isakeywordONE{thm}\isamarkupfalse%
\ lcx{\isacharunderscore}{\kern0pt}incl{\isacharunderscore}{\kern0pt}NI%
\isanewline%
}%
\SNIP{SIGA-Paper-Statements:thm:lcx-incl-NI-1}{%
\isa{{\isacharparenleft}{\kern0pt}{\isasymAnd}\isabound{{\isasymGamma}}\ \isabound{u}{\isachardot}{\kern0pt}\ {\isasymlbrakk}\isabound{{\isasymGamma}}\ {\isasymturnstile}\ \isabound{u}\ \isactrlbold N{\isacharsemicolon}{\kern0pt}\ \isabound{{\isasymGamma}}\ {\isasymturnstile}\ \isafree{Rv}\ \isactrlbold {\isasymcdot}\ \isabound{u}\ \isactrlbold {\isasymcdot}\ {\isacharparenleft}{\kern0pt}\isactrlbold n\isavar{b}{\isacharparenright}{\kern0pt}{\isasymrbrakk}\ {\isasymLongrightarrow}\ \isabound{{\isasymGamma}}\ {\isasymturnstile}\ \isafree{Rv}\ \isactrlbold {\isasymcdot}\ \isabound{u}\ \isactrlbold {\isasymcdot}\ {\isacharparenleft}{\kern0pt}\isactrlbold n\isavar{a}{\isacharparenright}{\kern0pt}{\isacharparenright}{\kern0pt}\ {\isasymLongrightarrow}\ {\isasymforall}\isabound{{\isasymGamma}}\ \isabound{c}{\isachardot}{\kern0pt}\ \isaconst{prf{\isacharunderscore}{\kern0pt}derives{\isachardot}{\kern0pt}entails}\ {\isacharparenleft}{\kern0pt}\isaconst{sri{\isacharunderscore}{\kern0pt}host{\isachardot}{\kern0pt}sri{\isacharunderscore}{\kern0pt}derives}\ {\isacharbraceleft}{\kern0pt}{\isadigit{1}}{\isadigit{0}}{\isacharcomma}{\kern0pt}\ {\isadigit{1}}{\isadigit{1}}{\isacharbraceright}{\kern0pt}\ \isaconst{lvnAr}\ {\isacharparenleft}{\kern0pt}\isaconst{lvgAnte}\ \isafree{Rv}\ {\isacharparenleft}{\kern0pt}\isaconst{lvgKU}\ \isafree{Rv}{\isacharparenright}{\kern0pt}\ {\isacharparenleft}{\kern0pt}\isaconst{lvgKH}\ \isafree{Rv}{\isacharparenright}{\kern0pt}{\isacharparenright}{\kern0pt}\ {\isacharparenleft}{\kern0pt}\isaconst{sri{\isacharunderscore}{\kern0pt}tab{\isachardot}{\kern0pt}sgf{\isacharunderscore}{\kern0pt}gfix}\ {\isacharbraceleft}{\kern0pt}{\isadigit{1}}{\isadigit{0}}{\isacharcomma}{\kern0pt}\ {\isadigit{1}}{\isadigit{1}}{\isacharbraceright}{\kern0pt}\ \isaconst{lvnAr}{\isacharparenright}{\kern0pt}\ {\isacharparenleft}{\kern0pt}\isaconst{lvgB}\ \isafree{Rv}\ \isavar{b}{\isacharparenright}{\kern0pt}{\isacharparenright}{\kern0pt}\ \isabound{{\isasymGamma}}\ \isabound{c}\ {\isasymlongrightarrow}\ \isaconst{prf{\isacharunderscore}{\kern0pt}derives{\isachardot}{\kern0pt}entails}\ {\isacharparenleft}{\kern0pt}\isaconst{sri{\isacharunderscore}{\kern0pt}host{\isachardot}{\kern0pt}sri{\isacharunderscore}{\kern0pt}derives}\ {\isacharbraceleft}{\kern0pt}{\isadigit{1}}{\isadigit{0}}{\isacharcomma}{\kern0pt}\ {\isadigit{1}}{\isadigit{1}}{\isacharbraceright}{\kern0pt}\ \isaconst{lvnAr}\ {\isacharparenleft}{\kern0pt}\isaconst{lvgAnte}\ \isafree{Rv}\ {\isacharparenleft}{\kern0pt}\isaconst{lvgKU}\ \isafree{Rv}{\isacharparenright}{\kern0pt}\ {\isacharparenleft}{\kern0pt}\isaconst{lvgKH}\ \isafree{Rv}{\isacharparenright}{\kern0pt}{\isacharparenright}{\kern0pt}\ {\isacharparenleft}{\kern0pt}\isaconst{sri{\isacharunderscore}{\kern0pt}tab{\isachardot}{\kern0pt}sgf{\isacharunderscore}{\kern0pt}gfix}\ {\isacharbraceleft}{\kern0pt}{\isadigit{1}}{\isadigit{0}}{\isacharcomma}{\kern0pt}\ {\isadigit{1}}{\isadigit{1}}{\isacharbraceright}{\kern0pt}\ \isaconst{lvnAr}{\isacharparenright}{\kern0pt}\ {\isacharparenleft}{\kern0pt}\isaconst{lvgB}\ \isafree{Rv}\ \isavar{a}{\isacharparenright}{\kern0pt}{\isacharparenright}{\kern0pt}\ \isabound{{\isasymGamma}}\ \isabound{c}}%
}%
\SNIP{SIGA-Paper-Statements:thm:lbm-skelg-0}{%
\isakeywordONE{thm}\isamarkupfalse%
\ lbm{\isacharunderscore}{\kern0pt}skelg%
\isanewline%
}%
\SNIP{SIGA-Paper-Statements:thm:lbm-skelg-1}{%
\isa{{\isasymlbrakk}\isaconst{Syntax{\isacharunderscore}{\kern0pt}Term{\isachardot}{\kern0pt}closed}\ {\isacharparenleft}{\kern0pt}\isactrlbold {\isasymlambda}\isavar{M}{\isacharparenright}{\kern0pt}{\isacharsemicolon}{\kern0pt}\ \isaconst{wftx}\ {\isacharbraceleft}{\kern0pt}{\isadigit{1}}{\isadigit{0}}{\isacharcomma}{\kern0pt}\ {\isadigit{1}}{\isadigit{1}}{\isacharbraceright}{\kern0pt}\ \isavar{M}{\isacharsemicolon}{\kern0pt}\ \isaconst{lbm{\isacharunderscore}{\kern0pt}StepPg}\ \isafree{Rv}\ \isavar{M}\ \isavar{bd}{\isacharsemicolon}{\kern0pt}\ \isaconst{wfcW}\ {\isacharparenleft}{\kern0pt}\isaconst{wftx}\ {\isacharbraceleft}{\kern0pt}{\isadigit{1}}{\isadigit{0}}{\isacharcomma}{\kern0pt}\ {\isadigit{1}}{\isadigit{1}}{\isacharbraceright}{\kern0pt}{\isacharparenright}{\kern0pt}\ \isavar{{\isasymGamma}}{\isacharsemicolon}{\kern0pt}\ \isaconst{prf{\isacharunderscore}{\kern0pt}derives{\isachardot}{\kern0pt}entails}\ {\isacharparenleft}{\kern0pt}\isaconst{sri{\isacharunderscore}{\kern0pt}host{\isachardot}{\kern0pt}sri{\isacharunderscore}{\kern0pt}derives}\ {\isacharbraceleft}{\kern0pt}{\isadigit{1}}{\isadigit{0}}{\isacharcomma}{\kern0pt}\ {\isadigit{1}}{\isadigit{1}}{\isacharbraceright}{\kern0pt}\ \isaconst{lvnAr}\ {\isacharparenleft}{\kern0pt}\isaconst{lvgAnte}\ \isafree{Rv}\ {\isacharparenleft}{\kern0pt}\isaconst{lvgKU}\ \isafree{Rv}{\isacharparenright}{\kern0pt}\ {\isacharparenleft}{\kern0pt}\isaconst{lvgKH}\ \isafree{Rv}{\isacharparenright}{\kern0pt}{\isacharparenright}{\kern0pt}\ {\isacharparenleft}{\kern0pt}\isaconst{sri{\isacharunderscore}{\kern0pt}tab{\isachardot}{\kern0pt}sgf{\isacharunderscore}{\kern0pt}gfix}\ {\isacharbraceleft}{\kern0pt}{\isadigit{1}}{\isadigit{0}}{\isacharcomma}{\kern0pt}\ {\isadigit{1}}{\isadigit{1}}{\isacharbraceright}{\kern0pt}\ \isaconst{lvnAr}{\isacharparenright}{\kern0pt}\ \isavar{bd}{\isacharparenright}{\kern0pt}\ \isavar{{\isasymGamma}}\ {\isacharparenleft}{\kern0pt}\isaconst{sri{\isacharunderscore}{\kern0pt}acc}\ \isafree{Rv}\ \isactrlbold {\isasymcdot}\ \isavar{y}{\isacharparenright}{\kern0pt}{\isacharsemicolon}{\kern0pt}\ \isaconst{prf{\isacharunderscore}{\kern0pt}derives{\isachardot}{\kern0pt}entails}\ {\isacharparenleft}{\kern0pt}\isaconst{sri{\isacharunderscore}{\kern0pt}host{\isachardot}{\kern0pt}sri{\isacharunderscore}{\kern0pt}derives}\ {\isacharbraceleft}{\kern0pt}{\isadigit{1}}{\isadigit{0}}{\isacharcomma}{\kern0pt}\ {\isadigit{1}}{\isadigit{1}}{\isacharbraceright}{\kern0pt}\ \isaconst{lvnAr}\ {\isacharparenleft}{\kern0pt}\isaconst{lvgAnte}\ \isafree{Rv}\ {\isacharparenleft}{\kern0pt}\isaconst{lvgKU}\ \isafree{Rv}{\isacharparenright}{\kern0pt}\ {\isacharparenleft}{\kern0pt}\isaconst{lvgKH}\ \isafree{Rv}{\isacharparenright}{\kern0pt}{\isacharparenright}{\kern0pt}\ {\isacharparenleft}{\kern0pt}\isaconst{sri{\isacharunderscore}{\kern0pt}tab{\isachardot}{\kern0pt}sgf{\isacharunderscore}{\kern0pt}gfix}\ {\isacharbraceleft}{\kern0pt}{\isadigit{1}}{\isadigit{0}}{\isacharcomma}{\kern0pt}\ {\isadigit{1}}{\isadigit{1}}{\isacharbraceright}{\kern0pt}\ \isaconst{lvnAr}{\isacharparenright}{\kern0pt}\ \isavar{bd}{\isacharparenright}{\kern0pt}\ \isavar{{\isasymGamma}}\ {\isacharparenleft}{\kern0pt}\isavar{y}\ \isactrlbold N{\isacharparenright}{\kern0pt}{\isasymrbrakk}\ {\isasymLongrightarrow}\ \isaconst{prf{\isacharunderscore}{\kern0pt}derives{\isachardot}{\kern0pt}entails}\ {\isacharparenleft}{\kern0pt}\isaconst{sri{\isacharunderscore}{\kern0pt}host{\isachardot}{\kern0pt}sri{\isacharunderscore}{\kern0pt}derives}\ {\isacharbraceleft}{\kern0pt}{\isadigit{1}}{\isadigit{0}}{\isacharcomma}{\kern0pt}\ {\isadigit{1}}{\isadigit{1}}{\isacharbraceright}{\kern0pt}\ \isaconst{lvnAr}\ {\isacharparenleft}{\kern0pt}\isaconst{lvgAnte}\ \isafree{Rv}\ {\isacharparenleft}{\kern0pt}\isaconst{lvgKU}\ \isafree{Rv}{\isacharparenright}{\kern0pt}\ {\isacharparenleft}{\kern0pt}\isaconst{lvgKH}\ \isafree{Rv}{\isacharparenright}{\kern0pt}{\isacharparenright}{\kern0pt}\ {\isacharparenleft}{\kern0pt}\isaconst{sri{\isacharunderscore}{\kern0pt}tab{\isachardot}{\kern0pt}sgf{\isacharunderscore}{\kern0pt}gfix}\ {\isacharbraceleft}{\kern0pt}{\isadigit{1}}{\isadigit{0}}{\isacharcomma}{\kern0pt}\ {\isadigit{1}}{\isadigit{1}}{\isacharbraceright}{\kern0pt}\ \isaconst{lvnAr}{\isacharparenright}{\kern0pt}\ \isavar{bd}{\isacharparenright}{\kern0pt}\ \isavar{{\isasymGamma}}\ {\isacharparenleft}{\kern0pt}\isaconst{bsub}\ \isavar{y}\ \isavar{M}{\isacharparenright}{\kern0pt}}%
}%
\SNIP{SIGA-Paper-Statements:thm:lvg-incl-le-0}{%
\isakeywordONE{thm}\isamarkupfalse%
\ lvg{\isacharunderscore}{\kern0pt}incl{\isacharunderscore}{\kern0pt}le%
\isanewline%
}%
\SNIP{SIGA-Paper-Statements:thm:lvg-incl-le-1}{%
\isa{\isavar{a}\ {\isacharequal}{\kern0pt}\ \isavar{b}\ {\isasymor}\ \isafree{Ltv}\ \isavar{a}\ \isavar{b}\ {\isasymLongrightarrow}\ {\isasymforall}\isabound{{\isasymGamma}}\ \isabound{c}{\isachardot}{\kern0pt}\ \isaconst{prf{\isacharunderscore}{\kern0pt}derives{\isachardot}{\kern0pt}entails}\ {\isacharparenleft}{\kern0pt}\isaconst{sri{\isacharunderscore}{\kern0pt}host{\isachardot}{\kern0pt}sri{\isacharunderscore}{\kern0pt}derives}\ {\isacharbraceleft}{\kern0pt}{\isadigit{1}}{\isadigit{0}}{\isacharcomma}{\kern0pt}\ {\isadigit{1}}{\isadigit{1}}{\isacharbraceright}{\kern0pt}\ \isaconst{lvnAr}\ {\isacharparenleft}{\kern0pt}\isaconst{lvgAnte}\ \isafree{Rv}\ {\isacharparenleft}{\kern0pt}\isaconst{lvgKU}\ \isafree{Rv}{\isacharparenright}{\kern0pt}\ {\isacharparenleft}{\kern0pt}\isaconst{lvgKH}\ \isafree{Rv}{\isacharparenright}{\kern0pt}{\isacharparenright}{\kern0pt}\ {\isacharparenleft}{\kern0pt}\isaconst{sri{\isacharunderscore}{\kern0pt}tab{\isachardot}{\kern0pt}sgf{\isacharunderscore}{\kern0pt}gfix}\ {\isacharbraceleft}{\kern0pt}{\isadigit{1}}{\isadigit{0}}{\isacharcomma}{\kern0pt}\ {\isadigit{1}}{\isadigit{1}}{\isacharbraceright}{\kern0pt}\ \isaconst{lvnAr}{\isacharparenright}{\kern0pt}\ {\isacharparenleft}{\kern0pt}\isaconst{lvgB}\ \isafree{Rv}\ \isavar{a}{\isacharparenright}{\kern0pt}{\isacharparenright}{\kern0pt}\ \isabound{{\isasymGamma}}\ \isabound{c}\ {\isasymlongrightarrow}\ \isaconst{prf{\isacharunderscore}{\kern0pt}derives{\isachardot}{\kern0pt}entails}\ {\isacharparenleft}{\kern0pt}\isaconst{sri{\isacharunderscore}{\kern0pt}host{\isachardot}{\kern0pt}sri{\isacharunderscore}{\kern0pt}derives}\ {\isacharbraceleft}{\kern0pt}{\isadigit{1}}{\isadigit{0}}{\isacharcomma}{\kern0pt}\ {\isadigit{1}}{\isadigit{1}}{\isacharbraceright}{\kern0pt}\ \isaconst{lvnAr}\ {\isacharparenleft}{\kern0pt}\isaconst{lvgAnte}\ \isafree{Rv}\ {\isacharparenleft}{\kern0pt}\isaconst{lvgKU}\ \isafree{Rv}{\isacharparenright}{\kern0pt}\ {\isacharparenleft}{\kern0pt}\isaconst{lvgKH}\ \isafree{Rv}{\isacharparenright}{\kern0pt}{\isacharparenright}{\kern0pt}\ {\isacharparenleft}{\kern0pt}\isaconst{sri{\isacharunderscore}{\kern0pt}tab{\isachardot}{\kern0pt}sgf{\isacharunderscore}{\kern0pt}gfix}\ {\isacharbraceleft}{\kern0pt}{\isadigit{1}}{\isadigit{0}}{\isacharcomma}{\kern0pt}\ {\isadigit{1}}{\isadigit{1}}{\isacharbraceright}{\kern0pt}\ \isaconst{lvnAr}{\isacharparenright}{\kern0pt}\ {\isacharparenleft}{\kern0pt}\isaconst{lvgB}\ \isafree{Rv}\ \isavar{b}{\isacharparenright}{\kern0pt}{\isacharparenright}{\kern0pt}\ \isabound{{\isasymGamma}}\ \isabound{c}}%
}%
\SNIP{SIGA-Paper-Statements:context:lvg+1-0}{%
\isakeywordONE{context}\isamarkupfalse%
\ lvg%
}%
\SNIP{SIGA-Paper-Statements:thm:lbm-SinB-Bg-0}{%
\isakeywordONE{thm}\isamarkupfalse%
\ lbm{\isacharunderscore}{\kern0pt}SinB{\isacharunderscore}{\kern0pt}Bg%
\isanewline%
}%
\SNIP{SIGA-Paper-Statements:thm:lbm-SinB-Bg-1}{%
\isa{{\isasymlbrakk}\isaconst{lvgb}\ \isafree{Rv}\ \isafree{Ltv}{\isacharsemicolon}{\kern0pt}\ \isavar{b}\ {\isacharequal}{\kern0pt}\ \isavar{c}\ {\isasymor}\ \isafree{Ltv}\ \isavar{b}\ \isavar{c}{\isacharsemicolon}{\kern0pt}\ \isaconst{wfcW}\ {\isacharparenleft}{\kern0pt}\isaconst{wftx}\ {\isacharbraceleft}{\kern0pt}{\isadigit{1}}{\isadigit{0}}{\isacharcomma}{\kern0pt}\ {\isadigit{1}}{\isadigit{1}}{\isacharbraceright}{\kern0pt}{\isacharparenright}{\kern0pt}\ \isavar{{\isasymGamma}}{\isasymrbrakk}\ {\isasymLongrightarrow}\ \isaconst{prf{\isacharunderscore}{\kern0pt}derives{\isachardot}{\kern0pt}entails}\ {\isacharparenleft}{\kern0pt}\isaconst{sri{\isacharunderscore}{\kern0pt}host{\isachardot}{\kern0pt}sri{\isacharunderscore}{\kern0pt}derives}\ {\isacharbraceleft}{\kern0pt}{\isadigit{1}}{\isadigit{0}}{\isacharcomma}{\kern0pt}\ {\isadigit{1}}{\isadigit{1}}{\isacharbraceright}{\kern0pt}\ \isaconst{lvnAr}\ {\isacharparenleft}{\kern0pt}\isaconst{lvgAnte}\ \isafree{Rv}\ {\isacharparenleft}{\kern0pt}\isaconst{lvgKU}\ \isafree{Rv}{\isacharparenright}{\kern0pt}\ {\isacharparenleft}{\kern0pt}\isaconst{lvgKH}\ \isafree{Rv}{\isacharparenright}{\kern0pt}{\isacharparenright}{\kern0pt}\ {\isacharparenleft}{\kern0pt}\isaconst{sri{\isacharunderscore}{\kern0pt}tab{\isachardot}{\kern0pt}sgf{\isacharunderscore}{\kern0pt}gfix}\ {\isacharbraceleft}{\kern0pt}{\isadigit{1}}{\isadigit{0}}{\isacharcomma}{\kern0pt}\ {\isadigit{1}}{\isadigit{1}}{\isacharbraceright}{\kern0pt}\ \isaconst{lvnAr}{\isacharparenright}{\kern0pt}\ {\isacharparenleft}{\kern0pt}\isaconst{lvgB}\ \isafree{Rv}\ \isavar{c}{\isacharparenright}{\kern0pt}{\isacharparenright}{\kern0pt}\ \isavar{{\isasymGamma}}\ {\isacharparenleft}{\kern0pt}\isaconst{lvw{\isacharunderscore}{\kern0pt}SinBSg}\ \isafree{Rv}\ \isavar{b}{\isacharparenright}{\kern0pt}}%
}%
\SNIP{SIGA-Paper-Statements:thm:lbm-SoutB-Bg-0}{%
\isakeywordONE{thm}\isamarkupfalse%
\ lbm{\isacharunderscore}{\kern0pt}SoutB{\isacharunderscore}{\kern0pt}Bg%
\isanewline%
}%
\SNIP{SIGA-Paper-Statements:thm:lbm-SoutB-Bg-1}{%
\isa{{\isasymlbrakk}\isaconst{lvgb}\ \isafree{Rv}\ \isafree{Ltv}{\isacharsemicolon}{\kern0pt}\ \isavar{b}\ {\isacharequal}{\kern0pt}\ \isavar{c}\ {\isasymor}\ \isafree{Ltv}\ \isavar{b}\ \isavar{c}{\isacharsemicolon}{\kern0pt}\ \isaconst{wfcW}\ {\isacharparenleft}{\kern0pt}\isaconst{wftx}\ {\isacharbraceleft}{\kern0pt}{\isadigit{1}}{\isadigit{0}}{\isacharcomma}{\kern0pt}\ {\isadigit{1}}{\isadigit{1}}{\isacharbraceright}{\kern0pt}{\isacharparenright}{\kern0pt}\ \isavar{{\isasymGamma}}{\isasymrbrakk}\ {\isasymLongrightarrow}\ \isaconst{prf{\isacharunderscore}{\kern0pt}derives{\isachardot}{\kern0pt}entails}\ {\isacharparenleft}{\kern0pt}\isaconst{sri{\isacharunderscore}{\kern0pt}host{\isachardot}{\kern0pt}sri{\isacharunderscore}{\kern0pt}derives}\ {\isacharbraceleft}{\kern0pt}{\isadigit{1}}{\isadigit{0}}{\isacharcomma}{\kern0pt}\ {\isadigit{1}}{\isadigit{1}}{\isacharbraceright}{\kern0pt}\ \isaconst{lvnAr}\ {\isacharparenleft}{\kern0pt}\isaconst{lvgAnte}\ \isafree{Rv}\ {\isacharparenleft}{\kern0pt}\isaconst{lvgKU}\ \isafree{Rv}{\isacharparenright}{\kern0pt}\ {\isacharparenleft}{\kern0pt}\isaconst{lvgKH}\ \isafree{Rv}{\isacharparenright}{\kern0pt}{\isacharparenright}{\kern0pt}\ {\isacharparenleft}{\kern0pt}\isaconst{sri{\isacharunderscore}{\kern0pt}tab{\isachardot}{\kern0pt}sgf{\isacharunderscore}{\kern0pt}gfix}\ {\isacharbraceleft}{\kern0pt}{\isadigit{1}}{\isadigit{0}}{\isacharcomma}{\kern0pt}\ {\isadigit{1}}{\isadigit{1}}{\isacharbraceright}{\kern0pt}\ \isaconst{lvnAr}{\isacharparenright}{\kern0pt}\ {\isacharparenleft}{\kern0pt}\isaconst{lvgB}\ \isafree{Rv}\ \isavar{c}{\isacharparenright}{\kern0pt}{\isacharparenright}{\kern0pt}\ \isavar{{\isasymGamma}}\ {\isacharparenleft}{\kern0pt}\isaconst{lvw{\isacharunderscore}{\kern0pt}SoutBSg}\ \isafree{Rv}\ \isavar{b}{\isacharparenright}{\kern0pt}}%
}%
\SNIP{SIGA-Paper-Statements:context:rga+68-0}{%
\isakeywordONE{context}\isamarkupfalse%
\ rga%
}%
\SNIP{SIGA-Paper-Statements:thm:lvg0-num-0}{%
\isakeywordONE{thm}\isamarkupfalse%
\ lvg{\isadigit{0}}{\isacharunderscore}{\kern0pt}num%
\isanewline%
}%
\SNIP{SIGA-Paper-Statements:thm:lvg0-num-1}{%
\isa{\isaconst{lvg{\isadigit{0}}}\ \isaconst{sri{\isacharunderscore}{\kern0pt}ltR}\ {\isacharparenleft}{\kern0pt}{\isacharless}{\kern0pt}{\isacharparenright}{\kern0pt}}%
}%
\SNIP{SIGA-Paper-Statements:thm:lvg-num-0}{%
\isakeywordONE{thm}\isamarkupfalse%
\ lvg{\isacharunderscore}{\kern0pt}num%
\isanewline%
}%
\SNIP{SIGA-Paper-Statements:thm:lvg-num-1}{%
\isa{\isaconst{lvg}\ \isaconst{sri{\isacharunderscore}{\kern0pt}ltR}\ {\isacharparenleft}{\kern0pt}{\isacharless}{\kern0pt}{\isacharparenright}{\kern0pt}\ {\isacharparenleft}{\kern0pt}{\isasymlambda}\isabound{u}{\isachardot}{\kern0pt}\ \isaconst{gapSub}\ {\isacharparenleft}{\kern0pt}\isactrlbold S\ \isabound{u}{\isacharparenright}{\kern0pt}{\isacharparenright}{\kern0pt}}%
}%
\SNIP{SIGA-Paper-Statements:thm:lvgb-num-0}{%
\isakeywordONE{thm}\isamarkupfalse%
\ lvgb{\isacharunderscore}{\kern0pt}num%
\isanewline%
}%
\SNIP{SIGA-Paper-Statements:thm:lvgb-num-1}{%
\isa{\isaconst{lvgb}\ \isaconst{sri{\isacharunderscore}{\kern0pt}ltR}\ {\isacharparenleft}{\kern0pt}{\isacharless}{\kern0pt}{\isacharparenright}{\kern0pt}}%
}%
\SNIP{SIGA-Paper-Statements:thm:lvgAccLaw-num-0}{%
\isakeywordONE{thm}\isamarkupfalse%
\ lvgAccLaw{\isacharunderscore}{\kern0pt}num%
\isanewline%
}%
\SNIP{SIGA-Paper-Statements:thm:lvgAccLaw-num-1}{%
\isa{\isaconst{lvgAccLaw}\ \isaconst{sri{\isacharunderscore}{\kern0pt}ltR}}%
}%
\SNIP{SIGA-Paper-Statements:thm:lvnL-lvg-0}{%
\isakeywordONE{thm}\isamarkupfalse%
\ lvnL{\isacharunderscore}{\kern0pt}lvg%
\isanewline%
}%
\SNIP{SIGA-Paper-Statements:thm:lvnL-lvg-1}{%
\isa{\isaconst{lvnL}\ {\isacharequal}{\kern0pt}\ \isaconst{lvgL}\ \isaconst{sri{\isacharunderscore}{\kern0pt}ltR}}%
}%
\SNIP{SIGA-Paper-Statements:thm:lvnCon-lvg-0}{%
\isakeywordONE{thm}\isamarkupfalse%
\ lvnCon{\isacharunderscore}{\kern0pt}lvg%
\isanewline%
}%
\SNIP{SIGA-Paper-Statements:thm:lvnCon-lvg-1}{%
\isa{\isaconst{lvnCon}\ {\isacharequal}{\kern0pt}\ \isaconst{lvgCon}\ \isaconst{sri{\isacharunderscore}{\kern0pt}ltR}}%
}%
\SNIP{SIGA-Paper-Statements:context:sgf-host+12-0}{%
\isakeywordONE{context}\isamarkupfalse%
\ sgf{\isacharunderscore}{\kern0pt}host%
}%
\SNIP{SIGA-Paper-Statements:thm:sgc-acc-cnf+1-0}{%
\isakeywordONE{thm}\isamarkupfalse%
\ sgc{\isacharunderscore}{\kern0pt}acc{\isacharunderscore}{\kern0pt}cnf%
\isanewline%
}%
\SNIP{SIGA-Paper-Statements:thm:sgc-acc-cnf+1-1}{%
\isa{{\isasymlbrakk}\isaconst{sgf{\isacharunderscore}{\kern0pt}host}\ \isavar{slt}\ \isavar{sR}\ \isavar{E}\ \isavar{ar}\ \isavar{lv}\ \isavar{ante}{\isacharsemicolon}{\kern0pt}\ \isaconst{wfcW}\ {\isacharparenleft}{\kern0pt}\isaconst{wftx}\ \isavar{E}{\isacharparenright}{\kern0pt}\ \isavar{{\isasymGamma}}{\isacharsemicolon}{\kern0pt}\ \isaconst{sri{\isacharunderscore}{\kern0pt}host{\isachardot}{\kern0pt}sgv{\isacharunderscore}{\kern0pt}entR}\ \isavar{E}\ \isavar{ar}\ \isavar{ante}\ {\isacharparenleft}{\kern0pt}\isaconst{sri{\isacharunderscore}{\kern0pt}tab{\isachardot}{\kern0pt}sgf{\isacharunderscore}{\kern0pt}gfix}\ \isavar{E}\ \isavar{ar}{\isacharparenright}{\kern0pt}\ \isavar{bnd}\ \isavar{{\isasymGamma}}\ {\isacharparenleft}{\kern0pt}\isavar{b}\ \isactrlbold N{\isacharparenright}{\kern0pt}{\isasymrbrakk}\ {\isasymLongrightarrow}\ \isaconst{sri{\isacharunderscore}{\kern0pt}host{\isachardot}{\kern0pt}sgv{\isacharunderscore}{\kern0pt}entR}\ \isavar{E}\ \isavar{ar}\ \isavar{ante}\ {\isacharparenleft}{\kern0pt}\isaconst{sri{\isacharunderscore}{\kern0pt}tab{\isachardot}{\kern0pt}sgf{\isacharunderscore}{\kern0pt}gfix}\ \isavar{E}\ \isavar{ar}{\isacharparenright}{\kern0pt}\ \isavar{bnd}\ \isavar{{\isasymGamma}}\ {\isacharparenleft}{\kern0pt}\isaconst{trmAcc}\ \isaconst{sri{\isacharunderscore}{\kern0pt}cnfR}\ \isactrlbold {\isasymcdot}\ \isavar{b}{\isacharparenright}{\kern0pt}}%
}%
\SNIP{SIGA-Paper-Statements:context:lvg+2-0}{%
\isakeywordONE{context}\isamarkupfalse%
\ lvg%
}%
\SNIP{SIGA-Paper-Statements:thm:lcx-cross+1-0}{%
\isakeywordONE{thm}\isamarkupfalse%
\ lcx{\isacharunderscore}{\kern0pt}cross%
\isanewline%
}%
\SNIP{SIGA-Paper-Statements:thm:lcx-cross+1-1}{%
\isa{{\isasymlbrakk}\isaconst{lvg}\ \isavar{Rv}\ \isavar{Ltv}\ \isavar{Dv}{\isacharsemicolon}{\kern0pt}\ \isaconst{lvgAccLaw}\ \isavar{Rv}{\isacharsemicolon}{\kern0pt}\ \isaconst{lvgb}\ \isavar{Rv}\ \isavar{Ltv}{\isacharsemicolon}{\kern0pt}\ \isavar{Ltv}\ \isavar{a}\ \isavar{c}{\isasymrbrakk}\ {\isasymLongrightarrow}\ \isaconst{prf{\isacharunderscore}{\kern0pt}derives{\isachardot}{\kern0pt}entails}\ {\isacharparenleft}{\kern0pt}\isaconst{sri{\isacharunderscore}{\kern0pt}host{\isachardot}{\kern0pt}sri{\isacharunderscore}{\kern0pt}derives}\ {\isacharbraceleft}{\kern0pt}{\isadigit{1}}{\isadigit{0}}{\isacharcomma}{\kern0pt}\ {\isadigit{1}}{\isadigit{1}}{\isacharbraceright}{\kern0pt}\ \isaconst{lvnAr}\ {\isacharparenleft}{\kern0pt}\isaconst{lvgAnte}\ \isavar{Rv}\ {\isacharparenleft}{\kern0pt}\isaconst{lvgKU}\ \isavar{Rv}{\isacharparenright}{\kern0pt}\ {\isacharparenleft}{\kern0pt}\isaconst{lvgKH}\ \isavar{Rv}{\isacharparenright}{\kern0pt}{\isacharparenright}{\kern0pt}\ {\isacharparenleft}{\kern0pt}\isaconst{sri{\isacharunderscore}{\kern0pt}tab{\isachardot}{\kern0pt}sgf{\isacharunderscore}{\kern0pt}gfix}\ {\isacharbraceleft}{\kern0pt}{\isadigit{1}}{\isadigit{0}}{\isacharcomma}{\kern0pt}\ {\isadigit{1}}{\isadigit{1}}{\isacharbraceright}{\kern0pt}\ \isaconst{lvnAr}{\isacharparenright}{\kern0pt}\ {\isacharparenleft}{\kern0pt}\isaconst{lvgB}\ \isavar{Rv}\ \isavar{c}{\isacharparenright}{\kern0pt}{\isacharparenright}{\kern0pt}\ {\isasymemptyset}\ {\isacharparenleft}{\kern0pt}\isaconst{lvgCon}\ \isavar{Rv}\ \isavar{a}{\isacharparenright}{\kern0pt}}%
}%
\SNIP{SIGA-Paper-Statements:thm:lcx-Con+1-0}{%
\isakeywordONE{thm}\isamarkupfalse%
\ lcx{\isacharunderscore}{\kern0pt}Con%
\isanewline%
}%
\SNIP{SIGA-Paper-Statements:thm:lcx-Con+1-1}{%
\isa{{\isasymlbrakk}\isaconst{lvg}\ \isavar{Rv}\ \isavar{Ltv}\ \isavar{Dv}{\isacharsemicolon}{\kern0pt}\ \isaconst{lvgAccLaw}\ \isavar{Rv}{\isacharsemicolon}{\kern0pt}\ \isaconst{lvgb}\ \isavar{Rv}\ \isavar{Ltv}{\isacharsemicolon}{\kern0pt}\ \isaconst{lvgOK}\ \isavar{Rv}\ \isavar{bd}\ \isavar{a}{\isacharsemicolon}{\kern0pt}\ {\isasymforall}\isabound{{\isasymGamma}}\ \isabound{k}\ \isabound{vs}{\isachardot}{\kern0pt}\ \isabound{k}\ {\isasymin}\ {\isacharbraceleft}{\kern0pt}{\isadigit{1}}{\isadigit{0}}{\isacharcomma}{\kern0pt}\ {\isadigit{1}}{\isadigit{1}}{\isacharbraceright}{\kern0pt}\ {\isasymlongrightarrow}\ {\isacharparenleft}{\kern0pt}{\isasymforall}\isabound{{\isasymphi}}{\isasymin}\isaconst{set}\ {\isacharparenleft}{\kern0pt}\isavar{bd}\ \isabound{k}\ {\isacharparenleft}{\kern0pt}\isactrlbold n\isavar{a}\ {\isacharhash}{\kern0pt}\ \isabound{vs}{\isacharparenright}{\kern0pt}{\isacharparenright}{\kern0pt}{\isachardot}{\kern0pt}\ \isaconst{prf{\isacharunderscore}{\kern0pt}derives{\isachardot}{\kern0pt}entails}\ {\isacharparenleft}{\kern0pt}\isaconst{sri{\isacharunderscore}{\kern0pt}host{\isachardot}{\kern0pt}sri{\isacharunderscore}{\kern0pt}derives}\ {\isacharbraceleft}{\kern0pt}{\isadigit{1}}{\isadigit{0}}{\isacharcomma}{\kern0pt}\ {\isadigit{1}}{\isadigit{1}}{\isacharbraceright}{\kern0pt}\ \isaconst{lvnAr}\ {\isacharparenleft}{\kern0pt}\isaconst{lvgAnte}\ \isavar{Rv}\ {\isacharparenleft}{\kern0pt}\isaconst{lvgKU}\ \isavar{Rv}{\isacharparenright}{\kern0pt}\ {\isacharparenleft}{\kern0pt}\isaconst{lvgKH}\ \isavar{Rv}{\isacharparenright}{\kern0pt}{\isacharparenright}{\kern0pt}\ {\isacharparenleft}{\kern0pt}\isaconst{sri{\isacharunderscore}{\kern0pt}tab{\isachardot}{\kern0pt}sgf{\isacharunderscore}{\kern0pt}gfix}\ {\isacharbraceleft}{\kern0pt}{\isadigit{1}}{\isadigit{0}}{\isacharcomma}{\kern0pt}\ {\isadigit{1}}{\isadigit{1}}{\isacharbraceright}{\kern0pt}\ \isaconst{lvnAr}{\isacharparenright}{\kern0pt}\ \isavar{bd}{\isacharparenright}{\kern0pt}\ \isabound{{\isasymGamma}}\ \isabound{{\isasymphi}}{\isacharparenright}{\kern0pt}{\isasymrbrakk}\ {\isasymLongrightarrow}\ \isaconst{prf{\isacharunderscore}{\kern0pt}derives{\isachardot}{\kern0pt}entails}\ {\isacharparenleft}{\kern0pt}\isaconst{sri{\isacharunderscore}{\kern0pt}host{\isachardot}{\kern0pt}sri{\isacharunderscore}{\kern0pt}derives}\ {\isacharbraceleft}{\kern0pt}{\isadigit{1}}{\isadigit{0}}{\isacharcomma}{\kern0pt}\ {\isadigit{1}}{\isadigit{1}}{\isacharbraceright}{\kern0pt}\ \isaconst{lvnAr}\ {\isacharparenleft}{\kern0pt}\isaconst{lvgAnte}\ \isavar{Rv}\ {\isacharparenleft}{\kern0pt}\isaconst{lvgKU}\ \isavar{Rv}{\isacharparenright}{\kern0pt}\ {\isacharparenleft}{\kern0pt}\isaconst{lvgKH}\ \isavar{Rv}{\isacharparenright}{\kern0pt}{\isacharparenright}{\kern0pt}\ {\isacharparenleft}{\kern0pt}\isaconst{sri{\isacharunderscore}{\kern0pt}tab{\isachardot}{\kern0pt}sgf{\isacharunderscore}{\kern0pt}gfix}\ {\isacharbraceleft}{\kern0pt}{\isadigit{1}}{\isadigit{0}}{\isacharcomma}{\kern0pt}\ {\isadigit{1}}{\isadigit{1}}{\isacharbraceright}{\kern0pt}\ \isaconst{lvnAr}{\isacharparenright}{\kern0pt}\ \isavar{bd}{\isacharparenright}{\kern0pt}\ {\isasymemptyset}\ {\isacharparenleft}{\kern0pt}\isaconst{lvgCon}\ \isavar{Rv}\ \isavar{a}{\isacharparenright}{\kern0pt}}%
}%
\SNIP{SIGA-Paper-Statements:thm:lbm-SinB-Bg+1-0}{%
\isakeywordONE{thm}\isamarkupfalse%
\ lbm{\isacharunderscore}{\kern0pt}SinB{\isacharunderscore}{\kern0pt}Bg%
\isanewline%
}%
\SNIP{SIGA-Paper-Statements:thm:lbm-SinB-Bg+1-1}{%
\isa{{\isasymlbrakk}\isaconst{lvg}\ \isavar{Rv}\ \isavar{Ltv}\ \isavar{Dv}{\isacharsemicolon}{\kern0pt}\ \isaconst{lvgb}\ \isavar{Rv}\ \isavar{Ltv}{\isacharsemicolon}{\kern0pt}\ \isavar{b}\ {\isacharequal}{\kern0pt}\ \isavar{c}\ {\isasymor}\ \isavar{Ltv}\ \isavar{b}\ \isavar{c}{\isacharsemicolon}{\kern0pt}\ \isaconst{wfcW}\ {\isacharparenleft}{\kern0pt}\isaconst{wftx}\ {\isacharbraceleft}{\kern0pt}{\isadigit{1}}{\isadigit{0}}{\isacharcomma}{\kern0pt}\ {\isadigit{1}}{\isadigit{1}}{\isacharbraceright}{\kern0pt}{\isacharparenright}{\kern0pt}\ \isavar{{\isasymGamma}}{\isasymrbrakk}\ {\isasymLongrightarrow}\ \isaconst{prf{\isacharunderscore}{\kern0pt}derives{\isachardot}{\kern0pt}entails}\ {\isacharparenleft}{\kern0pt}\isaconst{sri{\isacharunderscore}{\kern0pt}host{\isachardot}{\kern0pt}sri{\isacharunderscore}{\kern0pt}derives}\ {\isacharbraceleft}{\kern0pt}{\isadigit{1}}{\isadigit{0}}{\isacharcomma}{\kern0pt}\ {\isadigit{1}}{\isadigit{1}}{\isacharbraceright}{\kern0pt}\ \isaconst{lvnAr}\ {\isacharparenleft}{\kern0pt}\isaconst{lvgAnte}\ \isavar{Rv}\ {\isacharparenleft}{\kern0pt}\isaconst{lvgKU}\ \isavar{Rv}{\isacharparenright}{\kern0pt}\ {\isacharparenleft}{\kern0pt}\isaconst{lvgKH}\ \isavar{Rv}{\isacharparenright}{\kern0pt}{\isacharparenright}{\kern0pt}\ {\isacharparenleft}{\kern0pt}\isaconst{sri{\isacharunderscore}{\kern0pt}tab{\isachardot}{\kern0pt}sgf{\isacharunderscore}{\kern0pt}gfix}\ {\isacharbraceleft}{\kern0pt}{\isadigit{1}}{\isadigit{0}}{\isacharcomma}{\kern0pt}\ {\isadigit{1}}{\isadigit{1}}{\isacharbraceright}{\kern0pt}\ \isaconst{lvnAr}{\isacharparenright}{\kern0pt}\ {\isacharparenleft}{\kern0pt}\isaconst{lvgB}\ \isavar{Rv}\ \isavar{c}{\isacharparenright}{\kern0pt}{\isacharparenright}{\kern0pt}\ \isavar{{\isasymGamma}}\ {\isacharparenleft}{\kern0pt}\isaconst{lvw{\isacharunderscore}{\kern0pt}SinBSg}\ \isavar{Rv}\ \isavar{b}{\isacharparenright}{\kern0pt}}%
}%
\SNIP{SIGA-Paper-Statements:thm:lbm-SoutB-Bg+1-0}{%
\isakeywordONE{thm}\isamarkupfalse%
\ lbm{\isacharunderscore}{\kern0pt}SoutB{\isacharunderscore}{\kern0pt}Bg%
\isanewline%
}%
\SNIP{SIGA-Paper-Statements:thm:lbm-SoutB-Bg+1-1}{%
\isa{{\isasymlbrakk}\isaconst{lvg}\ \isavar{Rv}\ \isavar{Ltv}\ \isavar{Dv}{\isacharsemicolon}{\kern0pt}\ \isaconst{lvgb}\ \isavar{Rv}\ \isavar{Ltv}{\isacharsemicolon}{\kern0pt}\ \isavar{b}\ {\isacharequal}{\kern0pt}\ \isavar{c}\ {\isasymor}\ \isavar{Ltv}\ \isavar{b}\ \isavar{c}{\isacharsemicolon}{\kern0pt}\ \isaconst{wfcW}\ {\isacharparenleft}{\kern0pt}\isaconst{wftx}\ {\isacharbraceleft}{\kern0pt}{\isadigit{1}}{\isadigit{0}}{\isacharcomma}{\kern0pt}\ {\isadigit{1}}{\isadigit{1}}{\isacharbraceright}{\kern0pt}{\isacharparenright}{\kern0pt}\ \isavar{{\isasymGamma}}{\isasymrbrakk}\ {\isasymLongrightarrow}\ \isaconst{prf{\isacharunderscore}{\kern0pt}derives{\isachardot}{\kern0pt}entails}\ {\isacharparenleft}{\kern0pt}\isaconst{sri{\isacharunderscore}{\kern0pt}host{\isachardot}{\kern0pt}sri{\isacharunderscore}{\kern0pt}derives}\ {\isacharbraceleft}{\kern0pt}{\isadigit{1}}{\isadigit{0}}{\isacharcomma}{\kern0pt}\ {\isadigit{1}}{\isadigit{1}}{\isacharbraceright}{\kern0pt}\ \isaconst{lvnAr}\ {\isacharparenleft}{\kern0pt}\isaconst{lvgAnte}\ \isavar{Rv}\ {\isacharparenleft}{\kern0pt}\isaconst{lvgKU}\ \isavar{Rv}{\isacharparenright}{\kern0pt}\ {\isacharparenleft}{\kern0pt}\isaconst{lvgKH}\ \isavar{Rv}{\isacharparenright}{\kern0pt}{\isacharparenright}{\kern0pt}\ {\isacharparenleft}{\kern0pt}\isaconst{sri{\isacharunderscore}{\kern0pt}tab{\isachardot}{\kern0pt}sgf{\isacharunderscore}{\kern0pt}gfix}\ {\isacharbraceleft}{\kern0pt}{\isadigit{1}}{\isadigit{0}}{\isacharcomma}{\kern0pt}\ {\isadigit{1}}{\isadigit{1}}{\isacharbraceright}{\kern0pt}\ \isaconst{lvnAr}{\isacharparenright}{\kern0pt}\ {\isacharparenleft}{\kern0pt}\isaconst{lvgB}\ \isavar{Rv}\ \isavar{c}{\isacharparenright}{\kern0pt}{\isacharparenright}{\kern0pt}\ \isavar{{\isasymGamma}}\ {\isacharparenleft}{\kern0pt}\isaconst{lvw{\isacharunderscore}{\kern0pt}SoutBSg}\ \isavar{Rv}\ \isavar{b}{\isacharparenright}{\kern0pt}}%
}%
\SNIP{SIGA-Paper-Statements:context:lvg0+1-0}{%
\isakeywordONE{context}\isamarkupfalse%
\ lvg{\isadigit{0}}%
}%
\SNIP{SIGA-Paper-Statements:thm:lcx-cross-not+1-0}{%
\isakeywordONE{thm}\isamarkupfalse%
\ lcx{\isacharunderscore}{\kern0pt}cross{\isacharunderscore}{\kern0pt}not%
\isanewline%
}%
\SNIP{SIGA-Paper-Statements:thm:lcx-cross-not+1-1}{%
\isa{{\isasymlbrakk}\isaconst{lvg{\isadigit{0}}}\ \isavar{Rv}\ \isavar{Ltv}{\isacharsemicolon}{\kern0pt}\ \isaconst{sri{\isacharunderscore}{\kern0pt}ordv}\ {\isacharparenleft}{\kern0pt}{\isasymlambda}{\isacharunderscore}{\kern0pt}{\isachardot}{\kern0pt}\ \isavar{Ltv}{\isacharparenright}{\kern0pt}\ {\isacharparenleft}{\kern0pt}{\isasymlambda}{\isacharunderscore}{\kern0pt}{\isachardot}{\kern0pt}\ \isavar{Rv}{\isacharparenright}{\kern0pt}{\isacharsemicolon}{\kern0pt}\ {\isasymAnd}\isabound{{\isasymGamma}}\ \isabound{u}{\isachardot}{\kern0pt}\ {\isasymlbrakk}\isabound{{\isasymGamma}}\ {\isasymturnstile}\ \isabound{u}\ \isactrlbold N{\isacharsemicolon}{\kern0pt}\ \isabound{{\isasymGamma}}\ {\isasymturnstile}\ \isavar{Rv}\ \isactrlbold {\isasymcdot}\ \isabound{u}\ \isactrlbold {\isasymcdot}\ {\isacharparenleft}{\kern0pt}\isactrlbold n\isavar{b}{\isacharparenright}{\kern0pt}{\isasymrbrakk}\ {\isasymLongrightarrow}\ \isabound{{\isasymGamma}}\ {\isasymturnstile}\ \isavar{Rv}\ \isactrlbold {\isasymcdot}\ \isabound{u}\ \isactrlbold {\isasymcdot}\ {\isacharparenleft}{\kern0pt}\isactrlbold n\isavar{a}{\isacharparenright}{\kern0pt}{\isasymrbrakk}\ {\isasymLongrightarrow}\ {\isasymnot}\ \isaconst{prf{\isacharunderscore}{\kern0pt}derives{\isachardot}{\kern0pt}entails}\ {\isacharparenleft}{\kern0pt}\isaconst{sri{\isacharunderscore}{\kern0pt}host{\isachardot}{\kern0pt}sri{\isacharunderscore}{\kern0pt}derives}\ {\isacharbraceleft}{\kern0pt}{\isadigit{1}}{\isadigit{0}}{\isacharcomma}{\kern0pt}\ {\isadigit{1}}{\isadigit{1}}{\isacharbraceright}{\kern0pt}\ \isaconst{lvnAr}\ {\isacharparenleft}{\kern0pt}\isaconst{lvgAnte}\ \isavar{Rv}\ {\isacharparenleft}{\kern0pt}\isaconst{lvgKU}\ \isavar{Rv}{\isacharparenright}{\kern0pt}\ {\isacharparenleft}{\kern0pt}\isaconst{lvgKH}\ \isavar{Rv}{\isacharparenright}{\kern0pt}{\isacharparenright}{\kern0pt}\ {\isacharparenleft}{\kern0pt}\isaconst{sri{\isacharunderscore}{\kern0pt}tab{\isachardot}{\kern0pt}sgf{\isacharunderscore}{\kern0pt}gfix}\ {\isacharbraceleft}{\kern0pt}{\isadigit{1}}{\isadigit{0}}{\isacharcomma}{\kern0pt}\ {\isadigit{1}}{\isadigit{1}}{\isacharbraceright}{\kern0pt}\ \isaconst{lvnAr}{\isacharparenright}{\kern0pt}\ {\isacharparenleft}{\kern0pt}\isaconst{lvgB}\ \isavar{Rv}\ \isavar{b}{\isacharparenright}{\kern0pt}{\isacharparenright}{\kern0pt}\ {\isasymemptyset}\ {\isacharparenleft}{\kern0pt}\isaconst{lvgCon}\ \isavar{Rv}\ \isavar{a}{\isacharparenright}{\kern0pt}}%
}%
\SNIP{SIGA-Paper-Statements:thm:lcx-incl+1-0}{%
\isakeywordONE{thm}\isamarkupfalse%
\ lcx{\isacharunderscore}{\kern0pt}incl%
\isanewline%
}%
\SNIP{SIGA-Paper-Statements:thm:lcx-incl+1-1}{%
\isa{{\isasymlbrakk}\isaconst{lvg{\isadigit{0}}}\ \isavar{Rv}\ \isavar{Ltv}{\isacharsemicolon}{\kern0pt}\ \isaconst{lvgOK}\ \isavar{Rv}\ \isavar{bd}\ \isavar{b}{\isacharsemicolon}{\kern0pt}\ \isaconst{wfcW}\ {\isacharparenleft}{\kern0pt}\isaconst{wftx}\ {\isacharbraceleft}{\kern0pt}{\isadigit{1}}{\isadigit{0}}{\isacharcomma}{\kern0pt}\ {\isadigit{1}}{\isadigit{1}}{\isacharbraceright}{\kern0pt}{\isacharparenright}{\kern0pt}\ \isavar{{\isasymGamma}}{\isacharsemicolon}{\kern0pt}\ \isaconst{prf{\isacharunderscore}{\kern0pt}derives{\isachardot}{\kern0pt}entails}\ {\isacharparenleft}{\kern0pt}\isaconst{sri{\isacharunderscore}{\kern0pt}host{\isachardot}{\kern0pt}sri{\isacharunderscore}{\kern0pt}derives}\ {\isacharbraceleft}{\kern0pt}{\isadigit{1}}{\isadigit{0}}{\isacharcomma}{\kern0pt}\ {\isadigit{1}}{\isadigit{1}}{\isacharbraceright}{\kern0pt}\ \isaconst{lvnAr}\ {\isacharparenleft}{\kern0pt}\isaconst{lvgAnte}\ \isavar{Rv}\ {\isacharparenleft}{\kern0pt}\isaconst{lvgKU}\ \isavar{Rv}{\isacharparenright}{\kern0pt}\ {\isacharparenleft}{\kern0pt}\isaconst{lvgKH}\ \isavar{Rv}{\isacharparenright}{\kern0pt}{\isacharparenright}{\kern0pt}\ {\isacharparenleft}{\kern0pt}\isaconst{sri{\isacharunderscore}{\kern0pt}tab{\isachardot}{\kern0pt}sgf{\isacharunderscore}{\kern0pt}gfix}\ {\isacharbraceleft}{\kern0pt}{\isadigit{1}}{\isadigit{0}}{\isacharcomma}{\kern0pt}\ {\isadigit{1}}{\isadigit{1}}{\isacharbraceright}{\kern0pt}\ \isaconst{lvnAr}{\isacharparenright}{\kern0pt}\ \isavar{bd}{\isacharparenright}{\kern0pt}\ \isavar{{\isasymGamma}}\ {\isacharparenleft}{\kern0pt}\isavar{y}\ \isactrlbold N{\isacharparenright}{\kern0pt}{\isacharsemicolon}{\kern0pt}\ \isaconst{prf{\isacharunderscore}{\kern0pt}derives{\isachardot}{\kern0pt}entails}\ {\isacharparenleft}{\kern0pt}\isaconst{sri{\isacharunderscore}{\kern0pt}host{\isachardot}{\kern0pt}sri{\isacharunderscore}{\kern0pt}derives}\ {\isacharbraceleft}{\kern0pt}{\isadigit{1}}{\isadigit{0}}{\isacharcomma}{\kern0pt}\ {\isadigit{1}}{\isadigit{1}}{\isacharbraceright}{\kern0pt}\ \isaconst{lvnAr}\ {\isacharparenleft}{\kern0pt}\isaconst{lvgAnte}\ \isavar{Rv}\ {\isacharparenleft}{\kern0pt}\isaconst{lvgKU}\ \isavar{Rv}{\isacharparenright}{\kern0pt}\ {\isacharparenleft}{\kern0pt}\isaconst{lvgKH}\ \isavar{Rv}{\isacharparenright}{\kern0pt}{\isacharparenright}{\kern0pt}\ {\isacharparenleft}{\kern0pt}\isaconst{sri{\isacharunderscore}{\kern0pt}tab{\isachardot}{\kern0pt}sgf{\isacharunderscore}{\kern0pt}gfix}\ {\isacharbraceleft}{\kern0pt}{\isadigit{1}}{\isadigit{0}}{\isacharcomma}{\kern0pt}\ {\isadigit{1}}{\isadigit{1}}{\isacharbraceright}{\kern0pt}\ \isaconst{lvnAr}{\isacharparenright}{\kern0pt}\ \isavar{bd}{\isacharparenright}{\kern0pt}\ \isavar{{\isasymGamma}}\ {\isacharparenleft}{\kern0pt}\isavar{Rv}\ \isactrlbold {\isasymcdot}\ \isavar{y}\ \isactrlbold {\isasymcdot}\ {\isacharparenleft}{\kern0pt}\isactrlbold n\isavar{b}{\isacharparenright}{\kern0pt}{\isacharparenright}{\kern0pt}{\isacharsemicolon}{\kern0pt}\ \isaconst{prf{\isacharunderscore}{\kern0pt}derives{\isachardot}{\kern0pt}entails}\ {\isacharparenleft}{\kern0pt}\isaconst{sri{\isacharunderscore}{\kern0pt}host{\isachardot}{\kern0pt}sri{\isacharunderscore}{\kern0pt}derives}\ {\isacharbraceleft}{\kern0pt}{\isadigit{1}}{\isadigit{0}}{\isacharcomma}{\kern0pt}\ {\isadigit{1}}{\isadigit{1}}{\isacharbraceright}{\kern0pt}\ \isaconst{lvnAr}\ {\isacharparenleft}{\kern0pt}\isaconst{lvgAnte}\ \isavar{Rv}\ {\isacharparenleft}{\kern0pt}\isaconst{lvgKU}\ \isavar{Rv}{\isacharparenright}{\kern0pt}\ {\isacharparenleft}{\kern0pt}\isaconst{lvgKH}\ \isavar{Rv}{\isacharparenright}{\kern0pt}{\isacharparenright}{\kern0pt}\ {\isacharparenleft}{\kern0pt}\isaconst{sri{\isacharunderscore}{\kern0pt}tab{\isachardot}{\kern0pt}sgf{\isacharunderscore}{\kern0pt}gfix}\ {\isacharbraceleft}{\kern0pt}{\isadigit{1}}{\isadigit{0}}{\isacharcomma}{\kern0pt}\ {\isadigit{1}}{\isadigit{1}}{\isacharbraceright}{\kern0pt}\ \isaconst{lvnAr}{\isacharparenright}{\kern0pt}\ \isavar{bd}{\isacharparenright}{\kern0pt}\ \isavar{{\isasymGamma}}\ {\isacharparenleft}{\kern0pt}\isaconst{lvgTO}\ \isavar{Rv}\ {\isacharparenleft}{\kern0pt}\isaconst{lvgKU}\ \isavar{Rv}{\isacharparenright}{\kern0pt}\ {\isacharparenleft}{\kern0pt}\isaconst{lvgKH}\ \isavar{Rv}{\isacharparenright}{\kern0pt}\ \isavar{y}\ \isactrlbold {\isasymcdot}\ \isavar{j}{\isacharparenright}{\kern0pt}{\isacharsemicolon}{\kern0pt}\ \isaconst{prf{\isacharunderscore}{\kern0pt}derives{\isachardot}{\kern0pt}entails}\ {\isacharparenleft}{\kern0pt}\isaconst{sri{\isacharunderscore}{\kern0pt}host{\isachardot}{\kern0pt}sri{\isacharunderscore}{\kern0pt}derives}\ {\isacharbraceleft}{\kern0pt}{\isadigit{1}}{\isadigit{0}}{\isacharcomma}{\kern0pt}\ {\isadigit{1}}{\isadigit{1}}{\isacharbraceright}{\kern0pt}\ \isaconst{lvnAr}\ {\isacharparenleft}{\kern0pt}\isaconst{lvgAnte}\ \isavar{Rv}\ {\isacharparenleft}{\kern0pt}\isaconst{lvgKU}\ \isavar{Rv}{\isacharparenright}{\kern0pt}\ {\isacharparenleft}{\kern0pt}\isaconst{lvgKH}\ \isavar{Rv}{\isacharparenright}{\kern0pt}{\isacharparenright}{\kern0pt}\ {\isacharparenleft}{\kern0pt}\isaconst{sri{\isacharunderscore}{\kern0pt}tab{\isachardot}{\kern0pt}sgf{\isacharunderscore}{\kern0pt}gfix}\ {\isacharbraceleft}{\kern0pt}{\isadigit{1}}{\isadigit{0}}{\isacharcomma}{\kern0pt}\ {\isadigit{1}}{\isadigit{1}}{\isacharbraceright}{\kern0pt}\ \isaconst{lvnAr}{\isacharparenright}{\kern0pt}\ \isavar{bd}{\isacharparenright}{\kern0pt}\ \isavar{{\isasymGamma}}\ {\isacharparenleft}{\kern0pt}\isavar{j}\ \isactrlbold N{\isacharparenright}{\kern0pt}{\isacharsemicolon}{\kern0pt}\ \isaconst{wft}\ \isavar{j}{\isasymrbrakk}\ {\isasymLongrightarrow}\ \isaconst{prf{\isacharunderscore}{\kern0pt}derives{\isachardot}{\kern0pt}entails}\ {\isacharparenleft}{\kern0pt}\isaconst{sri{\isacharunderscore}{\kern0pt}host{\isachardot}{\kern0pt}sri{\isacharunderscore}{\kern0pt}derives}\ {\isacharbraceleft}{\kern0pt}{\isadigit{1}}{\isadigit{0}}{\isacharcomma}{\kern0pt}\ {\isadigit{1}}{\isadigit{1}}{\isacharbraceright}{\kern0pt}\ \isaconst{lvnAr}\ {\isacharparenleft}{\kern0pt}\isaconst{lvgAnte}\ \isavar{Rv}\ {\isacharparenleft}{\kern0pt}\isaconst{lvgKU}\ \isavar{Rv}{\isacharparenright}{\kern0pt}\ {\isacharparenleft}{\kern0pt}\isaconst{lvgKH}\ \isavar{Rv}{\isacharparenright}{\kern0pt}{\isacharparenright}{\kern0pt}\ {\isacharparenleft}{\kern0pt}\isaconst{sri{\isacharunderscore}{\kern0pt}tab{\isachardot}{\kern0pt}sgf{\isacharunderscore}{\kern0pt}gfix}\ {\isacharbraceleft}{\kern0pt}{\isadigit{1}}{\isadigit{0}}{\isacharcomma}{\kern0pt}\ {\isadigit{1}}{\isadigit{1}}{\isacharbraceright}{\kern0pt}\ \isaconst{lvnAr}{\isacharparenright}{\kern0pt}\ \isavar{bd}{\isacharparenright}{\kern0pt}\ \isavar{{\isasymGamma}}\ {\isacharparenleft}{\kern0pt}\isaconst{lvgT}\ \isavar{Rv}\ {\isacharparenleft}{\kern0pt}\isaconst{lvgKU}\ \isavar{Rv}{\isacharparenright}{\kern0pt}\ {\isacharparenleft}{\kern0pt}\isaconst{lvgKH}\ \isavar{Rv}{\isacharparenright}{\kern0pt}\ \isavar{b}\ \isactrlbold {\isasymcdot}\ \isavar{j}{\isacharparenright}{\kern0pt}}%
}%
\SNIP{SIGA-Paper-Statements:thm:lcx-incl-NI+1-0}{%
\isakeywordONE{thm}\isamarkupfalse%
\ lcx{\isacharunderscore}{\kern0pt}incl{\isacharunderscore}{\kern0pt}NI%
\isanewline%
}%
\SNIP{SIGA-Paper-Statements:thm:lcx-incl-NI+1-1}{%
\isa{{\isasymlbrakk}\isaconst{lvg{\isadigit{0}}}\ \isavar{Rv}\ \isavar{Ltv}{\isacharsemicolon}{\kern0pt}\ {\isasymAnd}\isabound{{\isasymGamma}}\ \isabound{u}{\isachardot}{\kern0pt}\ {\isasymlbrakk}\isabound{{\isasymGamma}}\ {\isasymturnstile}\ \isabound{u}\ \isactrlbold N{\isacharsemicolon}{\kern0pt}\ \isabound{{\isasymGamma}}\ {\isasymturnstile}\ \isavar{Rv}\ \isactrlbold {\isasymcdot}\ \isabound{u}\ \isactrlbold {\isasymcdot}\ {\isacharparenleft}{\kern0pt}\isactrlbold n\isavar{b}{\isacharparenright}{\kern0pt}{\isasymrbrakk}\ {\isasymLongrightarrow}\ \isabound{{\isasymGamma}}\ {\isasymturnstile}\ \isavar{Rv}\ \isactrlbold {\isasymcdot}\ \isabound{u}\ \isactrlbold {\isasymcdot}\ {\isacharparenleft}{\kern0pt}\isactrlbold n\isavar{a}{\isacharparenright}{\kern0pt}{\isasymrbrakk}\ {\isasymLongrightarrow}\ {\isasymforall}\isabound{{\isasymGamma}}\ \isabound{c}{\isachardot}{\kern0pt}\ \isaconst{prf{\isacharunderscore}{\kern0pt}derives{\isachardot}{\kern0pt}entails}\ {\isacharparenleft}{\kern0pt}\isaconst{sri{\isacharunderscore}{\kern0pt}host{\isachardot}{\kern0pt}sri{\isacharunderscore}{\kern0pt}derives}\ {\isacharbraceleft}{\kern0pt}{\isadigit{1}}{\isadigit{0}}{\isacharcomma}{\kern0pt}\ {\isadigit{1}}{\isadigit{1}}{\isacharbraceright}{\kern0pt}\ \isaconst{lvnAr}\ {\isacharparenleft}{\kern0pt}\isaconst{lvgAnte}\ \isavar{Rv}\ {\isacharparenleft}{\kern0pt}\isaconst{lvgKU}\ \isavar{Rv}{\isacharparenright}{\kern0pt}\ {\isacharparenleft}{\kern0pt}\isaconst{lvgKH}\ \isavar{Rv}{\isacharparenright}{\kern0pt}{\isacharparenright}{\kern0pt}\ {\isacharparenleft}{\kern0pt}\isaconst{sri{\isacharunderscore}{\kern0pt}tab{\isachardot}{\kern0pt}sgf{\isacharunderscore}{\kern0pt}gfix}\ {\isacharbraceleft}{\kern0pt}{\isadigit{1}}{\isadigit{0}}{\isacharcomma}{\kern0pt}\ {\isadigit{1}}{\isadigit{1}}{\isacharbraceright}{\kern0pt}\ \isaconst{lvnAr}{\isacharparenright}{\kern0pt}\ {\isacharparenleft}{\kern0pt}\isaconst{lvgB}\ \isavar{Rv}\ \isavar{b}{\isacharparenright}{\kern0pt}{\isacharparenright}{\kern0pt}\ \isabound{{\isasymGamma}}\ \isabound{c}\ {\isasymlongrightarrow}\ \isaconst{prf{\isacharunderscore}{\kern0pt}derives{\isachardot}{\kern0pt}entails}\ {\isacharparenleft}{\kern0pt}\isaconst{sri{\isacharunderscore}{\kern0pt}host{\isachardot}{\kern0pt}sri{\isacharunderscore}{\kern0pt}derives}\ {\isacharbraceleft}{\kern0pt}{\isadigit{1}}{\isadigit{0}}{\isacharcomma}{\kern0pt}\ {\isadigit{1}}{\isadigit{1}}{\isacharbraceright}{\kern0pt}\ \isaconst{lvnAr}\ {\isacharparenleft}{\kern0pt}\isaconst{lvgAnte}\ \isavar{Rv}\ {\isacharparenleft}{\kern0pt}\isaconst{lvgKU}\ \isavar{Rv}{\isacharparenright}{\kern0pt}\ {\isacharparenleft}{\kern0pt}\isaconst{lvgKH}\ \isavar{Rv}{\isacharparenright}{\kern0pt}{\isacharparenright}{\kern0pt}\ {\isacharparenleft}{\kern0pt}\isaconst{sri{\isacharunderscore}{\kern0pt}tab{\isachardot}{\kern0pt}sgf{\isacharunderscore}{\kern0pt}gfix}\ {\isacharbraceleft}{\kern0pt}{\isadigit{1}}{\isadigit{0}}{\isacharcomma}{\kern0pt}\ {\isadigit{1}}{\isadigit{1}}{\isacharbraceright}{\kern0pt}\ \isaconst{lvnAr}{\isacharparenright}{\kern0pt}\ {\isacharparenleft}{\kern0pt}\isaconst{lvgB}\ \isavar{Rv}\ \isavar{a}{\isacharparenright}{\kern0pt}{\isacharparenright}{\kern0pt}\ \isabound{{\isasymGamma}}\ \isabound{c}}%
}%
\SNIP{SIGA-Paper-Statements:thm:lbm-skelg+1-0}{%
\isakeywordONE{thm}\isamarkupfalse%
\ lbm{\isacharunderscore}{\kern0pt}skelg%
\isanewline%
}%
\SNIP{SIGA-Paper-Statements:thm:lbm-skelg+1-1}{%
\isa{{\isasymlbrakk}\isaconst{lvg{\isadigit{0}}}\ \isavar{Rv}\ \isavar{Ltv}{\isacharsemicolon}{\kern0pt}\ \isaconst{Syntax{\isacharunderscore}{\kern0pt}Term{\isachardot}{\kern0pt}closed}\ {\isacharparenleft}{\kern0pt}\isactrlbold {\isasymlambda}\isavar{M}{\isacharparenright}{\kern0pt}{\isacharsemicolon}{\kern0pt}\ \isaconst{wftx}\ {\isacharbraceleft}{\kern0pt}{\isadigit{1}}{\isadigit{0}}{\isacharcomma}{\kern0pt}\ {\isadigit{1}}{\isadigit{1}}{\isacharbraceright}{\kern0pt}\ \isavar{M}{\isacharsemicolon}{\kern0pt}\ \isaconst{lbm{\isacharunderscore}{\kern0pt}StepPg}\ \isavar{Rv}\ \isavar{M}\ \isavar{bd}{\isacharsemicolon}{\kern0pt}\ \isaconst{wfcW}\ {\isacharparenleft}{\kern0pt}\isaconst{wftx}\ {\isacharbraceleft}{\kern0pt}{\isadigit{1}}{\isadigit{0}}{\isacharcomma}{\kern0pt}\ {\isadigit{1}}{\isadigit{1}}{\isacharbraceright}{\kern0pt}{\isacharparenright}{\kern0pt}\ \isavar{{\isasymGamma}}{\isacharsemicolon}{\kern0pt}\ \isaconst{prf{\isacharunderscore}{\kern0pt}derives{\isachardot}{\kern0pt}entails}\ {\isacharparenleft}{\kern0pt}\isaconst{sri{\isacharunderscore}{\kern0pt}host{\isachardot}{\kern0pt}sri{\isacharunderscore}{\kern0pt}derives}\ {\isacharbraceleft}{\kern0pt}{\isadigit{1}}{\isadigit{0}}{\isacharcomma}{\kern0pt}\ {\isadigit{1}}{\isadigit{1}}{\isacharbraceright}{\kern0pt}\ \isaconst{lvnAr}\ {\isacharparenleft}{\kern0pt}\isaconst{lvgAnte}\ \isavar{Rv}\ {\isacharparenleft}{\kern0pt}\isaconst{lvgKU}\ \isavar{Rv}{\isacharparenright}{\kern0pt}\ {\isacharparenleft}{\kern0pt}\isaconst{lvgKH}\ \isavar{Rv}{\isacharparenright}{\kern0pt}{\isacharparenright}{\kern0pt}\ {\isacharparenleft}{\kern0pt}\isaconst{sri{\isacharunderscore}{\kern0pt}tab{\isachardot}{\kern0pt}sgf{\isacharunderscore}{\kern0pt}gfix}\ {\isacharbraceleft}{\kern0pt}{\isadigit{1}}{\isadigit{0}}{\isacharcomma}{\kern0pt}\ {\isadigit{1}}{\isadigit{1}}{\isacharbraceright}{\kern0pt}\ \isaconst{lvnAr}{\isacharparenright}{\kern0pt}\ \isavar{bd}{\isacharparenright}{\kern0pt}\ \isavar{{\isasymGamma}}\ {\isacharparenleft}{\kern0pt}\isaconst{sri{\isacharunderscore}{\kern0pt}acc}\ \isavar{Rv}\ \isactrlbold {\isasymcdot}\ \isavar{y}{\isacharparenright}{\kern0pt}{\isacharsemicolon}{\kern0pt}\ \isaconst{prf{\isacharunderscore}{\kern0pt}derives{\isachardot}{\kern0pt}entails}\ {\isacharparenleft}{\kern0pt}\isaconst{sri{\isacharunderscore}{\kern0pt}host{\isachardot}{\kern0pt}sri{\isacharunderscore}{\kern0pt}derives}\ {\isacharbraceleft}{\kern0pt}{\isadigit{1}}{\isadigit{0}}{\isacharcomma}{\kern0pt}\ {\isadigit{1}}{\isadigit{1}}{\isacharbraceright}{\kern0pt}\ \isaconst{lvnAr}\ {\isacharparenleft}{\kern0pt}\isaconst{lvgAnte}\ \isavar{Rv}\ {\isacharparenleft}{\kern0pt}\isaconst{lvgKU}\ \isavar{Rv}{\isacharparenright}{\kern0pt}\ {\isacharparenleft}{\kern0pt}\isaconst{lvgKH}\ \isavar{Rv}{\isacharparenright}{\kern0pt}{\isacharparenright}{\kern0pt}\ {\isacharparenleft}{\kern0pt}\isaconst{sri{\isacharunderscore}{\kern0pt}tab{\isachardot}{\kern0pt}sgf{\isacharunderscore}{\kern0pt}gfix}\ {\isacharbraceleft}{\kern0pt}{\isadigit{1}}{\isadigit{0}}{\isacharcomma}{\kern0pt}\ {\isadigit{1}}{\isadigit{1}}{\isacharbraceright}{\kern0pt}\ \isaconst{lvnAr}{\isacharparenright}{\kern0pt}\ \isavar{bd}{\isacharparenright}{\kern0pt}\ \isavar{{\isasymGamma}}\ {\isacharparenleft}{\kern0pt}\isavar{y}\ \isactrlbold N{\isacharparenright}{\kern0pt}{\isasymrbrakk}\ {\isasymLongrightarrow}\ \isaconst{prf{\isacharunderscore}{\kern0pt}derives{\isachardot}{\kern0pt}entails}\ {\isacharparenleft}{\kern0pt}\isaconst{sri{\isacharunderscore}{\kern0pt}host{\isachardot}{\kern0pt}sri{\isacharunderscore}{\kern0pt}derives}\ {\isacharbraceleft}{\kern0pt}{\isadigit{1}}{\isadigit{0}}{\isacharcomma}{\kern0pt}\ {\isadigit{1}}{\isadigit{1}}{\isacharbraceright}{\kern0pt}\ \isaconst{lvnAr}\ {\isacharparenleft}{\kern0pt}\isaconst{lvgAnte}\ \isavar{Rv}\ {\isacharparenleft}{\kern0pt}\isaconst{lvgKU}\ \isavar{Rv}{\isacharparenright}{\kern0pt}\ {\isacharparenleft}{\kern0pt}\isaconst{lvgKH}\ \isavar{Rv}{\isacharparenright}{\kern0pt}{\isacharparenright}{\kern0pt}\ {\isacharparenleft}{\kern0pt}\isaconst{sri{\isacharunderscore}{\kern0pt}tab{\isachardot}{\kern0pt}sgf{\isacharunderscore}{\kern0pt}gfix}\ {\isacharbraceleft}{\kern0pt}{\isadigit{1}}{\isadigit{0}}{\isacharcomma}{\kern0pt}\ {\isadigit{1}}{\isadigit{1}}{\isacharbraceright}{\kern0pt}\ \isaconst{lvnAr}{\isacharparenright}{\kern0pt}\ \isavar{bd}{\isacharparenright}{\kern0pt}\ \isavar{{\isasymGamma}}\ {\isacharparenleft}{\kern0pt}\isaconst{bsub}\ \isavar{y}\ \isavar{M}{\isacharparenright}{\kern0pt}}%
}%
\SNIP{SIGA-Paper-Statements:thm:lvg-incl-le+1-0}{%
\isakeywordONE{thm}\isamarkupfalse%
\ lvg{\isacharunderscore}{\kern0pt}incl{\isacharunderscore}{\kern0pt}le%
\isanewline%
}%
\SNIP{SIGA-Paper-Statements:thm:lvg-incl-le+1-1}{%
\isa{{\isasymlbrakk}\isaconst{lvg{\isadigit{0}}}\ \isavar{Rv}\ \isavar{Ltv}{\isacharsemicolon}{\kern0pt}\ \isavar{a}\ {\isacharequal}{\kern0pt}\ \isavar{b}\ {\isasymor}\ \isavar{Ltv}\ \isavar{a}\ \isavar{b}{\isasymrbrakk}\ {\isasymLongrightarrow}\ {\isasymforall}\isabound{{\isasymGamma}}\ \isabound{c}{\isachardot}{\kern0pt}\ \isaconst{prf{\isacharunderscore}{\kern0pt}derives{\isachardot}{\kern0pt}entails}\ {\isacharparenleft}{\kern0pt}\isaconst{sri{\isacharunderscore}{\kern0pt}host{\isachardot}{\kern0pt}sri{\isacharunderscore}{\kern0pt}derives}\ {\isacharbraceleft}{\kern0pt}{\isadigit{1}}{\isadigit{0}}{\isacharcomma}{\kern0pt}\ {\isadigit{1}}{\isadigit{1}}{\isacharbraceright}{\kern0pt}\ \isaconst{lvnAr}\ {\isacharparenleft}{\kern0pt}\isaconst{lvgAnte}\ \isavar{Rv}\ {\isacharparenleft}{\kern0pt}\isaconst{lvgKU}\ \isavar{Rv}{\isacharparenright}{\kern0pt}\ {\isacharparenleft}{\kern0pt}\isaconst{lvgKH}\ \isavar{Rv}{\isacharparenright}{\kern0pt}{\isacharparenright}{\kern0pt}\ {\isacharparenleft}{\kern0pt}\isaconst{sri{\isacharunderscore}{\kern0pt}tab{\isachardot}{\kern0pt}sgf{\isacharunderscore}{\kern0pt}gfix}\ {\isacharbraceleft}{\kern0pt}{\isadigit{1}}{\isadigit{0}}{\isacharcomma}{\kern0pt}\ {\isadigit{1}}{\isadigit{1}}{\isacharbraceright}{\kern0pt}\ \isaconst{lvnAr}{\isacharparenright}{\kern0pt}\ {\isacharparenleft}{\kern0pt}\isaconst{lvgB}\ \isavar{Rv}\ \isavar{a}{\isacharparenright}{\kern0pt}{\isacharparenright}{\kern0pt}\ \isabound{{\isasymGamma}}\ \isabound{c}\ {\isasymlongrightarrow}\ \isaconst{prf{\isacharunderscore}{\kern0pt}derives{\isachardot}{\kern0pt}entails}\ {\isacharparenleft}{\kern0pt}\isaconst{sri{\isacharunderscore}{\kern0pt}host{\isachardot}{\kern0pt}sri{\isacharunderscore}{\kern0pt}derives}\ {\isacharbraceleft}{\kern0pt}{\isadigit{1}}{\isadigit{0}}{\isacharcomma}{\kern0pt}\ {\isadigit{1}}{\isadigit{1}}{\isacharbraceright}{\kern0pt}\ \isaconst{lvnAr}\ {\isacharparenleft}{\kern0pt}\isaconst{lvgAnte}\ \isavar{Rv}\ {\isacharparenleft}{\kern0pt}\isaconst{lvgKU}\ \isavar{Rv}{\isacharparenright}{\kern0pt}\ {\isacharparenleft}{\kern0pt}\isaconst{lvgKH}\ \isavar{Rv}{\isacharparenright}{\kern0pt}{\isacharparenright}{\kern0pt}\ {\isacharparenleft}{\kern0pt}\isaconst{sri{\isacharunderscore}{\kern0pt}tab{\isachardot}{\kern0pt}sgf{\isacharunderscore}{\kern0pt}gfix}\ {\isacharbraceleft}{\kern0pt}{\isadigit{1}}{\isadigit{0}}{\isacharcomma}{\kern0pt}\ {\isadigit{1}}{\isadigit{1}}{\isacharbraceright}{\kern0pt}\ \isaconst{lvnAr}{\isacharparenright}{\kern0pt}\ {\isacharparenleft}{\kern0pt}\isaconst{lvgB}\ \isavar{Rv}\ \isavar{b}{\isacharparenright}{\kern0pt}{\isacharparenright}{\kern0pt}\ \isabound{{\isasymGamma}}\ \isabound{c}}%
}%
\SNIP{SIGA-Paper-Statements:context:rga+69-0}{%
\isakeywordONE{context}\isamarkupfalse%
\ rga%
}%
\SNIP{SIGA-Paper-Statements:thm:lcd-tab-0}{%
\isakeywordONE{thm}\isamarkupfalse%
\ lcd{\isacharunderscore}{\kern0pt}tab%
\isanewline%
}%
\SNIP{SIGA-Paper-Statements:thm:lcd-tab-1}{%
\isa{\isaconst{sri{\isacharunderscore}{\kern0pt}tab}\ \isaconst{sri{\isacharunderscore}{\kern0pt}cnf{\isacharunderscore}{\kern0pt}slt}\ \isaconst{sri{\isacharunderscore}{\kern0pt}cnf{\isacharunderscore}{\kern0pt}sR}\ {\isacharbraceleft}{\kern0pt}{\isadigit{1}}{\isadigit{0}}{\isacharcomma}{\kern0pt}\ {\isadigit{1}}{\isadigit{1}}{\isacharbraceright}{\kern0pt}\ \isaconst{lvnAr}\ \isaconst{lvnLv}\ {\isacharparenleft}{\kern0pt}\isaconst{lvgAnte}\ \isaconst{sri{\isacharunderscore}{\kern0pt}cnfR}\ {\isacharparenleft}{\kern0pt}\isaconst{lvgKU}\ \isaconst{sri{\isacharunderscore}{\kern0pt}cnfR}{\isacharparenright}{\kern0pt}\ {\isacharparenleft}{\kern0pt}\isaconst{lvgKH}\ \isaconst{sri{\isacharunderscore}{\kern0pt}cnfR}{\isacharparenright}{\kern0pt}{\isacharparenright}{\kern0pt}}%
}%
\SNIP{SIGA-Paper-Statements:thm:sri-cnf-ordv-0}{%
\isakeywordONE{thm}\isamarkupfalse%
\ sri{\isacharunderscore}{\kern0pt}cnf{\isacharunderscore}{\kern0pt}ordv%
\isanewline%
}%
\SNIP{SIGA-Paper-Statements:thm:sri-cnf-ordv-1}{%
\isa{\isaconst{sri{\isacharunderscore}{\kern0pt}ordv}\ \isaconst{sri{\isacharunderscore}{\kern0pt}cnf{\isacharunderscore}{\kern0pt}slt}\ \isaconst{sri{\isacharunderscore}{\kern0pt}cnf{\isacharunderscore}{\kern0pt}sR}}%
}%
\SNIP{SIGA-Paper-Statements:thm:sri-cnf-lt-zero-0}{%
\isakeywordONE{thm}\isamarkupfalse%
\ sri{\isacharunderscore}{\kern0pt}cnf{\isacharunderscore}{\kern0pt}lt{\isacharunderscore}{\kern0pt}zero%
\isanewline%
}%
\SNIP{SIGA-Paper-Statements:thm:sri-cnf-lt-zero-1}{%
\isa{{\isasymnot}\ \isaconst{sri{\isacharunderscore}{\kern0pt}cnf{\isacharunderscore}{\kern0pt}lt}\ \isavar{a}\ {\isadigit{0}}}%
}%
\SNIP{SIGA-Paper-Statements:thm:sri-cnf-lt-irrefl-0}{%
\isakeywordONE{thm}\isamarkupfalse%
\ sri{\isacharunderscore}{\kern0pt}cnf{\isacharunderscore}{\kern0pt}lt{\isacharunderscore}{\kern0pt}irrefl%
\isanewline%
}%
\SNIP{SIGA-Paper-Statements:thm:sri-cnf-lt-irrefl-1}{%
\isa{{\isasymnot}\ \isaconst{sri{\isacharunderscore}{\kern0pt}cnf{\isacharunderscore}{\kern0pt}lt}\ \isavar{a}\ \isavar{a}}%
}%
\SNIP{SIGA-Paper-Statements:thm:c3-antisym-0}{%
\isakeywordONE{thm}\isamarkupfalse%
\ c{\isadigit{3}}{\isacharunderscore}{\kern0pt}antisym%
\isanewline%
}%
\SNIP{SIGA-Paper-Statements:thm:c3-antisym-1}{%
\isa{{\isasymlbrakk}\isavar{{\isasymGamma}}\ {\isasymturnstile}\ \isavar{x}\ \isactrlbold N{\isacharsemicolon}{\kern0pt}\ \isavar{{\isasymGamma}}\ {\isasymturnstile}\ \isavar{y}\ \isactrlbold N{\isacharsemicolon}{\kern0pt}\ \isavar{{\isasymGamma}}\ {\isasymturnstile}\ \isaconst{cmp}\ \isaconst{isCNFIdx}\ \isactrlbold {\isasymcdot}\ \isactrlbold {\isadigit{0}}\ \isactrlbold {\isasymcdot}\ \isavar{x}\ \isactrlbold {\isasymnoteq}\ \isactrlbold {\isadigit{0}}{\isacharsemicolon}{\kern0pt}\ \isavar{{\isasymGamma}}\ {\isasymturnstile}\ \isaconst{cmp}\ \isaconst{isCNFIdx}\ \isactrlbold {\isasymcdot}\ \isactrlbold {\isadigit{0}}\ \isactrlbold {\isasymcdot}\ \isavar{y}\ \isactrlbold {\isasymnoteq}\ \isactrlbold {\isadigit{0}}{\isacharsemicolon}{\kern0pt}\ \isavar{{\isasymGamma}}\ {\isasymturnstile}\ \isaconst{cmp}\ \isaconst{cmp{\isadigit{3}}Idx}\ \isactrlbold {\isasymcdot}\ \isavar{x}\ \isactrlbold {\isasymcdot}\ \isavar{y}\ \isactrlbold {\isacharequal}{\kern0pt}\ \isactrlbold n\isaconst{Suc}\ {\isadigit{0}}{\isasymrbrakk}\ {\isasymLongrightarrow}\ \isavar{{\isasymGamma}}\ {\isasymturnstile}\ \isavar{x}\ \isactrlbold {\isacharequal}{\kern0pt}\ \isavar{y}}%
}%
\SNIP{SIGA-Paper-Statements:thm:lnp-cnf-dn-0}{%
\isakeywordONE{thm}\isamarkupfalse%
\ lnp{\isacharunderscore}{\kern0pt}cnf{\isacharunderscore}{\kern0pt}dn%
\isanewline%
}%
\SNIP{SIGA-Paper-Statements:thm:lnp-cnf-dn-1}{%
\isa{{\isasymlbrakk}\isavar{{\isasymGamma}}\ {\isasymturnstile}\ \isavar{u}\ \isactrlbold N{\isacharsemicolon}{\kern0pt}\ \isavar{{\isasymGamma}}\ {\isasymturnstile}\ \isaconst{sri{\isacharunderscore}{\kern0pt}cnfR}\ \isactrlbold {\isasymcdot}\ \isavar{u}\ \isactrlbold {\isasymcdot}\ {\isacharparenleft}{\kern0pt}\isactrlbold n\isavar{a}{\isacharparenright}{\kern0pt}{\isacharsemicolon}{\kern0pt}\ \isaconst{sri{\isacharunderscore}{\kern0pt}cnf{\isacharunderscore}{\kern0pt}lt}\ \isavar{a}\ \isavar{c}\ {\isasymor}\ \isavar{a}\ {\isacharequal}{\kern0pt}\ \isavar{c}{\isasymrbrakk}\ {\isasymLongrightarrow}\ \isavar{{\isasymGamma}}\ {\isasymturnstile}\ \isaconst{sri{\isacharunderscore}{\kern0pt}cnfR}\ \isactrlbold {\isasymcdot}\ \isavar{u}\ \isactrlbold {\isasymcdot}\ {\isacharparenleft}{\kern0pt}\isactrlbold n\isavar{c}{\isacharparenright}{\kern0pt}}%
}%
\SNIP{SIGA-Paper-Statements:thm:lcd-incl-om-om1-0}{%
\isakeywordONE{thm}\isamarkupfalse%
\ lcd{\isacharunderscore}{\kern0pt}incl{\isacharunderscore}{\kern0pt}om{\isacharunderscore}{\kern0pt}om{\isadigit{1}}%
\isanewline%
}%
\SNIP{SIGA-Paper-Statements:thm:lcd-incl-om-om1-1}{%
\isa{{\isasymforall}\isabound{{\isasymGamma}}\ \isabound{{\isasymphi}}{\isachardot}{\kern0pt}\ \isaconst{prf{\isacharunderscore}{\kern0pt}derives{\isachardot}{\kern0pt}entails}\ {\isacharparenleft}{\kern0pt}\isaconst{sri{\isacharunderscore}{\kern0pt}host{\isachardot}{\kern0pt}sri{\isacharunderscore}{\kern0pt}derives}\ {\isacharbraceleft}{\kern0pt}{\isadigit{1}}{\isadigit{0}}{\isacharcomma}{\kern0pt}\ {\isadigit{1}}{\isadigit{1}}{\isacharbraceright}{\kern0pt}\ \isaconst{lvnAr}\ {\isacharparenleft}{\kern0pt}\isaconst{lvgAnte}\ \isaconst{sri{\isacharunderscore}{\kern0pt}cnfR}\ {\isacharparenleft}{\kern0pt}\isaconst{lvgKU}\ \isaconst{sri{\isacharunderscore}{\kern0pt}cnfR}{\isacharparenright}{\kern0pt}\ {\isacharparenleft}{\kern0pt}\isaconst{lvgKH}\ \isaconst{sri{\isacharunderscore}{\kern0pt}cnfR}{\isacharparenright}{\kern0pt}{\isacharparenright}{\kern0pt}\ {\isacharparenleft}{\kern0pt}\isaconst{sri{\isacharunderscore}{\kern0pt}tab{\isachardot}{\kern0pt}sgf{\isacharunderscore}{\kern0pt}gfix}\ {\isacharbraceleft}{\kern0pt}{\isadigit{1}}{\isadigit{0}}{\isacharcomma}{\kern0pt}\ {\isadigit{1}}{\isadigit{1}}{\isacharbraceright}{\kern0pt}\ \isaconst{lvnAr}{\isacharparenright}{\kern0pt}\ {\isacharparenleft}{\kern0pt}\isaconst{lvgB}\ \isaconst{sri{\isacharunderscore}{\kern0pt}cnfR}\ {\isacharparenleft}{\kern0pt}\isaconst{veb{\isacharunderscore}{\kern0pt}code}\ {\isacharparenleft}{\kern0pt}\isaconst{VPhi}\ \isaconst{VZ}\ {\isacharparenleft}{\kern0pt}\isaconst{vfin}\ {\isadigit{1}}{\isacharparenright}{\kern0pt}\ \isaconst{VZ}{\isacharparenright}{\kern0pt}{\isacharparenright}{\kern0pt}{\isacharparenright}{\kern0pt}{\isacharparenright}{\kern0pt}\ \isabound{{\isasymGamma}}\ \isabound{{\isasymphi}}\ {\isasymlongrightarrow}\ \isaconst{prf{\isacharunderscore}{\kern0pt}derives{\isachardot}{\kern0pt}entails}\ {\isacharparenleft}{\kern0pt}\isaconst{sri{\isacharunderscore}{\kern0pt}host{\isachardot}{\kern0pt}sri{\isacharunderscore}{\kern0pt}derives}\ {\isacharbraceleft}{\kern0pt}{\isadigit{1}}{\isadigit{0}}{\isacharcomma}{\kern0pt}\ {\isadigit{1}}{\isadigit{1}}{\isacharbraceright}{\kern0pt}\ \isaconst{lvnAr}\ {\isacharparenleft}{\kern0pt}\isaconst{lvgAnte}\ \isaconst{sri{\isacharunderscore}{\kern0pt}cnfR}\ {\isacharparenleft}{\kern0pt}\isaconst{lvgKU}\ \isaconst{sri{\isacharunderscore}{\kern0pt}cnfR}{\isacharparenright}{\kern0pt}\ {\isacharparenleft}{\kern0pt}\isaconst{lvgKH}\ \isaconst{sri{\isacharunderscore}{\kern0pt}cnfR}{\isacharparenright}{\kern0pt}{\isacharparenright}{\kern0pt}\ {\isacharparenleft}{\kern0pt}\isaconst{sri{\isacharunderscore}{\kern0pt}tab{\isachardot}{\kern0pt}sgf{\isacharunderscore}{\kern0pt}gfix}\ {\isacharbraceleft}{\kern0pt}{\isadigit{1}}{\isadigit{0}}{\isacharcomma}{\kern0pt}\ {\isadigit{1}}{\isadigit{1}}{\isacharbraceright}{\kern0pt}\ \isaconst{lvnAr}{\isacharparenright}{\kern0pt}\ {\isacharparenleft}{\kern0pt}\isaconst{lvgB}\ \isaconst{sri{\isacharunderscore}{\kern0pt}cnfR}\ {\isacharparenleft}{\kern0pt}\isaconst{veb{\isacharunderscore}{\kern0pt}code}\ {\isacharparenleft}{\kern0pt}\isaconst{VPhi}\ \isaconst{VZ}\ {\isacharparenleft}{\kern0pt}\isaconst{vfin}\ {\isadigit{1}}{\isacharparenright}{\kern0pt}\ {\isacharparenleft}{\kern0pt}\isaconst{vfin}\ {\isadigit{1}}{\isacharparenright}{\kern0pt}{\isacharparenright}{\kern0pt}{\isacharparenright}{\kern0pt}{\isacharparenright}{\kern0pt}{\isacharparenright}{\kern0pt}\ \isabound{{\isasymGamma}}\ \isabound{{\isasymphi}}}%
}%
\SNIP{SIGA-Paper-Statements:context:lvg0+2-0}{%
\isakeywordONE{context}\isamarkupfalse%
\ lvg{\isadigit{0}}%
}%
\SNIP{SIGA-Paper-Statements:thm:lcx-IN-0}{%
\isakeywordONE{thm}\isamarkupfalse%
\ lcx{\isacharunderscore}{\kern0pt}IN%
\isanewline%
}%
\SNIP{SIGA-Paper-Statements:thm:lcx-IN-1}{%
\isa{\isaconst{lvgOK}\ \isafree{Rv}\ \isavar{bd}\ \isavar{a}\ {\isasymLongrightarrow}\ \isaconst{c{\isadigit{3}}x{\isacharunderscore}{\kern0pt}trc{\isachardot}{\kern0pt}c{\isadigit{3}}x{\isacharunderscore}{\kern0pt}riIN}\ {\isacharbraceleft}{\kern0pt}{\isadigit{1}}{\isadigit{0}}{\isacharcomma}{\kern0pt}\ {\isadigit{1}}{\isadigit{1}}{\isacharbraceright}{\kern0pt}\ \isaconst{lvnAr}\ {\isacharparenleft}{\kern0pt}\isaconst{lvgAnte}\ \isafree{Rv}\ {\isacharparenleft}{\kern0pt}\isaconst{lvgKU}\ \isafree{Rv}{\isacharparenright}{\kern0pt}\ {\isacharparenleft}{\kern0pt}\isaconst{lvgKH}\ \isafree{Rv}{\isacharparenright}{\kern0pt}{\isacharparenright}{\kern0pt}\ \isavar{bd}\ {\isacharparenleft}{\kern0pt}\isaconst{c{\isadigit{3}}xPhi}\ {\isacharparenleft}{\kern0pt}\isaconst{lvgS}\ \isafree{Rv}\ {\isacharparenleft}{\kern0pt}\isaconst{lvgKU}\ \isafree{Rv}{\isacharparenright}{\kern0pt}\ {\isacharparenleft}{\kern0pt}\isaconst{lvgKH}\ \isafree{Rv}{\isacharparenright}{\kern0pt}\ {\isacharparenleft}{\kern0pt}\isactrlbold n\isavar{a}{\isacharparenright}{\kern0pt}\ {\isacharparenleft}{\kern0pt}\isactrlbold n\isavar{a}{\isacharparenright}{\kern0pt}{\isacharparenright}{\kern0pt}{\isacharparenright}{\kern0pt}\ {\isacharparenleft}{\kern0pt}\isaconst{lvgS}\ \isafree{Rv}\ {\isacharparenleft}{\kern0pt}\isaconst{lvgKU}\ \isafree{Rv}{\isacharparenright}{\kern0pt}\ {\isacharparenleft}{\kern0pt}\isaconst{lvgKH}\ \isafree{Rv}{\isacharparenright}{\kern0pt}\ {\isacharparenleft}{\kern0pt}\isactrlbold n\isavar{a}{\isacharparenright}{\kern0pt}\ {\isacharparenleft}{\kern0pt}\isactrlbold n\isavar{a}{\isacharparenright}{\kern0pt}{\isacharparenright}{\kern0pt}}%
}%
\SNIP{SIGA-Paper-Statements:thm:lvgOK-B-0}{%
\isakeywordONE{thm}\isamarkupfalse%
\ lvgOK{\isacharunderscore}{\kern0pt}B%
\isanewline%
}%
\SNIP{SIGA-Paper-Statements:thm:lvgOK-B-1}{%
\isa{\isavar{n}\ {\isacharequal}{\kern0pt}\ \isavar{c}\ {\isasymor}\ \isafree{Ltv}\ \isavar{n}\ \isavar{c}\ {\isasymLongrightarrow}\ \isaconst{lvgOK}\ \isafree{Rv}\ {\isacharparenleft}{\kern0pt}\isaconst{lvgB}\ \isafree{Rv}\ \isavar{c}{\isacharparenright}{\kern0pt}\ \isavar{n}}%
}%
\SNIP{SIGA-Paper-Statements:thm:lvg-OK-kit-0}{%
\isakeywordONE{thm}\isamarkupfalse%
\ lvg{\isacharunderscore}{\kern0pt}OK{\isacharunderscore}{\kern0pt}kit%
\isanewline%
}%
\SNIP{SIGA-Paper-Statements:thm:lvg-OK-kit-1}{%
\isa{{\isasymlbrakk}\isaconst{lvgOK}\ \isafree{Rv}\ \isavar{bd}\ \isavar{b}{\isacharsemicolon}{\kern0pt}\ \isafree{Ltv}\ \isavar{a}\ \isavar{b}{\isasymrbrakk}\ {\isasymLongrightarrow}\ {\isasymforall}\isabound{{\isasymGamma}}\ \isabound{k}\ \isabound{vs}{\isachardot}{\kern0pt}\ \isabound{k}\ {\isasymin}\ {\isacharbraceleft}{\kern0pt}{\isadigit{1}}{\isadigit{0}}{\isacharcomma}{\kern0pt}\ {\isadigit{1}}{\isadigit{1}}{\isacharbraceright}{\kern0pt}\ {\isasymlongrightarrow}\ {\isacharparenleft}{\kern0pt}{\isasymforall}\isabound{{\isasymphi}}{\isasymin}\isaconst{set}\ {\isacharparenleft}{\kern0pt}\isavar{bd}\ \isabound{k}\ {\isacharparenleft}{\kern0pt}\isactrlbold n\isavar{a}\ {\isacharhash}{\kern0pt}\ \isabound{vs}{\isacharparenright}{\kern0pt}{\isacharparenright}{\kern0pt}{\isachardot}{\kern0pt}\ \isaconst{prf{\isacharunderscore}{\kern0pt}derives{\isachardot}{\kern0pt}entails}\ {\isacharparenleft}{\kern0pt}\isaconst{sri{\isacharunderscore}{\kern0pt}host{\isachardot}{\kern0pt}sri{\isacharunderscore}{\kern0pt}derives}\ {\isacharbraceleft}{\kern0pt}{\isadigit{1}}{\isadigit{0}}{\isacharcomma}{\kern0pt}\ {\isadigit{1}}{\isadigit{1}}{\isacharbraceright}{\kern0pt}\ \isaconst{lvnAr}\ {\isacharparenleft}{\kern0pt}\isaconst{lvgAnte}\ \isafree{Rv}\ {\isacharparenleft}{\kern0pt}\isaconst{lvgKU}\ \isafree{Rv}{\isacharparenright}{\kern0pt}\ {\isacharparenleft}{\kern0pt}\isaconst{lvgKH}\ \isafree{Rv}{\isacharparenright}{\kern0pt}{\isacharparenright}{\kern0pt}\ {\isacharparenleft}{\kern0pt}\isaconst{sri{\isacharunderscore}{\kern0pt}tab{\isachardot}{\kern0pt}sgf{\isacharunderscore}{\kern0pt}gfix}\ {\isacharbraceleft}{\kern0pt}{\isadigit{1}}{\isadigit{0}}{\isacharcomma}{\kern0pt}\ {\isadigit{1}}{\isadigit{1}}{\isacharbraceright}{\kern0pt}\ \isaconst{lvnAr}{\isacharparenright}{\kern0pt}\ \isavar{bd}{\isacharparenright}{\kern0pt}\ \isabound{{\isasymGamma}}\ \isabound{{\isasymphi}}{\isacharparenright}{\kern0pt}}%
}%
\SNIP{SIGA-Paper-Statements:thm:lvg-goedel2-0}{%
\isakeywordONE{thm}\isamarkupfalse%
\ lvg{\isacharunderscore}{\kern0pt}goedel{\isadigit{2}}%
\isanewline%
}%
\SNIP{SIGA-Paper-Statements:thm:lvg-goedel2-1}{%
\isa{\isaconst{sri{\isacharunderscore}{\kern0pt}ordv}\ {\isacharparenleft}{\kern0pt}{\isasymlambda}{\isacharunderscore}{\kern0pt}{\isachardot}{\kern0pt}\ \isafree{Ltv}{\isacharparenright}{\kern0pt}\ {\isacharparenleft}{\kern0pt}{\isasymlambda}{\isacharunderscore}{\kern0pt}{\isachardot}{\kern0pt}\ \isafree{Rv}{\isacharparenright}{\kern0pt}\ {\isasymLongrightarrow}\ {\isasymnot}\ \isaconst{prf{\isacharunderscore}{\kern0pt}derives{\isachardot}{\kern0pt}entails}\ {\isacharparenleft}{\kern0pt}\isaconst{sri{\isacharunderscore}{\kern0pt}host{\isachardot}{\kern0pt}sri{\isacharunderscore}{\kern0pt}derives}\ {\isacharbraceleft}{\kern0pt}{\isadigit{1}}{\isadigit{0}}{\isacharcomma}{\kern0pt}\ {\isadigit{1}}{\isadigit{1}}{\isacharbraceright}{\kern0pt}\ \isaconst{lvnAr}\ {\isacharparenleft}{\kern0pt}\isaconst{lvgAnte}\ \isafree{Rv}\ {\isacharparenleft}{\kern0pt}\isaconst{lvgKU}\ \isafree{Rv}{\isacharparenright}{\kern0pt}\ {\isacharparenleft}{\kern0pt}\isaconst{lvgKH}\ \isafree{Rv}{\isacharparenright}{\kern0pt}{\isacharparenright}{\kern0pt}\ {\isacharparenleft}{\kern0pt}\isaconst{sri{\isacharunderscore}{\kern0pt}tab{\isachardot}{\kern0pt}sgf{\isacharunderscore}{\kern0pt}gfix}\ {\isacharbraceleft}{\kern0pt}{\isadigit{1}}{\isadigit{0}}{\isacharcomma}{\kern0pt}\ {\isadigit{1}}{\isadigit{1}}{\isacharbraceright}{\kern0pt}\ \isaconst{lvnAr}{\isacharparenright}{\kern0pt}\ {\isacharparenleft}{\kern0pt}\isaconst{lvgB}\ \isafree{Rv}\ \isavar{a}{\isacharparenright}{\kern0pt}{\isacharparenright}{\kern0pt}\ {\isasymemptyset}\ {\isacharparenleft}{\kern0pt}\isaconst{lvgCon}\ \isafree{Rv}\ \isavar{a}{\isacharparenright}{\kern0pt}}%
}%
\SNIP{SIGA-Paper-Statements:context:lvg+3-0}{%
\isakeywordONE{context}\isamarkupfalse%
\ lvg%
}%
\SNIP{SIGA-Paper-Statements:thm:lvg-step-cond-0}{%
\isakeywordONE{thm}\isamarkupfalse%
\ lvg{\isacharunderscore}{\kern0pt}step{\isacharunderscore}{\kern0pt}cond%
\isanewline%
}%
\SNIP{SIGA-Paper-Statements:thm:lvg-step-cond-1}{%
\isa{{\isasymlbrakk}\isaconst{lvgAccLaw}\ \isafree{Rv}{\isacharsemicolon}{\kern0pt}\ \isaconst{lvgOK}\ \isafree{Rv}\ \isavar{bd}\ \isavar{a}{\isacharsemicolon}{\kern0pt}\ {\isasymforall}\isabound{{\isasymGamma}}\ \isabound{k}\ \isabound{vs}{\isachardot}{\kern0pt}\ \isabound{k}\ {\isasymin}\ {\isacharbraceleft}{\kern0pt}{\isadigit{1}}{\isadigit{0}}{\isacharcomma}{\kern0pt}\ {\isadigit{1}}{\isadigit{1}}{\isacharbraceright}{\kern0pt}\ {\isasymlongrightarrow}\ {\isacharparenleft}{\kern0pt}{\isasymforall}\isabound{{\isasymphi}}{\isasymin}\isaconst{set}\ {\isacharparenleft}{\kern0pt}\isavar{bd}\ \isabound{k}\ {\isacharparenleft}{\kern0pt}\isactrlbold n\isavar{a}\ {\isacharhash}{\kern0pt}\ \isabound{vs}{\isacharparenright}{\kern0pt}{\isacharparenright}{\kern0pt}{\isachardot}{\kern0pt}\ \isaconst{prf{\isacharunderscore}{\kern0pt}derives{\isachardot}{\kern0pt}entails}\ {\isacharparenleft}{\kern0pt}\isaconst{sri{\isacharunderscore}{\kern0pt}host{\isachardot}{\kern0pt}sri{\isacharunderscore}{\kern0pt}derives}\ {\isacharbraceleft}{\kern0pt}{\isadigit{1}}{\isadigit{0}}{\isacharcomma}{\kern0pt}\ {\isadigit{1}}{\isadigit{1}}{\isacharbraceright}{\kern0pt}\ \isaconst{lvnAr}\ {\isacharparenleft}{\kern0pt}\isaconst{lvgAnte}\ \isafree{Rv}\ {\isacharparenleft}{\kern0pt}\isaconst{lvgKU}\ \isafree{Rv}{\isacharparenright}{\kern0pt}\ {\isacharparenleft}{\kern0pt}\isaconst{lvgKH}\ \isafree{Rv}{\isacharparenright}{\kern0pt}{\isacharparenright}{\kern0pt}\ {\isacharparenleft}{\kern0pt}\isaconst{sri{\isacharunderscore}{\kern0pt}tab{\isachardot}{\kern0pt}sgf{\isacharunderscore}{\kern0pt}gfix}\ {\isacharbraceleft}{\kern0pt}{\isadigit{1}}{\isadigit{0}}{\isacharcomma}{\kern0pt}\ {\isadigit{1}}{\isadigit{1}}{\isacharbraceright}{\kern0pt}\ \isaconst{lvnAr}{\isacharparenright}{\kern0pt}\ \isavar{bd}{\isacharparenright}{\kern0pt}\ \isabound{{\isasymGamma}}\ \isabound{{\isasymphi}}{\isacharparenright}{\kern0pt}{\isacharsemicolon}{\kern0pt}\ \isaconst{c{\isadigit{3}}x{\isacharunderscore}{\kern0pt}trc{\isachardot}{\kern0pt}c{\isadigit{3}}x{\isacharunderscore}{\kern0pt}riIN}\ {\isacharbraceleft}{\kern0pt}{\isadigit{1}}{\isadigit{0}}{\isacharcomma}{\kern0pt}\ {\isadigit{1}}{\isadigit{1}}{\isacharbraceright}{\kern0pt}\ \isaconst{lvnAr}\ {\isacharparenleft}{\kern0pt}\isaconst{lvgAnte}\ \isafree{Rv}\ {\isacharparenleft}{\kern0pt}\isaconst{lvgKU}\ \isafree{Rv}{\isacharparenright}{\kern0pt}\ {\isacharparenleft}{\kern0pt}\isaconst{lvgKH}\ \isafree{Rv}{\isacharparenright}{\kern0pt}{\isacharparenright}{\kern0pt}\ \isavar{bd}\ {\isacharparenleft}{\kern0pt}\isaconst{c{\isadigit{3}}xPhi}\ {\isacharparenleft}{\kern0pt}\isaconst{lvgS}\ \isafree{Rv}\ {\isacharparenleft}{\kern0pt}\isaconst{lvgKU}\ \isafree{Rv}{\isacharparenright}{\kern0pt}\ {\isacharparenleft}{\kern0pt}\isaconst{lvgKH}\ \isafree{Rv}{\isacharparenright}{\kern0pt}\ {\isacharparenleft}{\kern0pt}\isactrlbold n\isavar{a}{\isacharparenright}{\kern0pt}\ {\isacharparenleft}{\kern0pt}\isactrlbold n\isavar{a}{\isacharparenright}{\kern0pt}{\isacharparenright}{\kern0pt}{\isacharparenright}{\kern0pt}\ {\isacharparenleft}{\kern0pt}\isaconst{lvgS}\ \isafree{Rv}\ {\isacharparenleft}{\kern0pt}\isaconst{lvgKU}\ \isafree{Rv}{\isacharparenright}{\kern0pt}\ {\isacharparenleft}{\kern0pt}\isaconst{lvgKH}\ \isafree{Rv}{\isacharparenright}{\kern0pt}\ {\isacharparenleft}{\kern0pt}\isactrlbold n\isavar{a}{\isacharparenright}{\kern0pt}\ {\isacharparenleft}{\kern0pt}\isactrlbold n\isavar{a}{\isacharparenright}{\kern0pt}{\isacharparenright}{\kern0pt}{\isacharsemicolon}{\kern0pt}\ \isaconst{c{\isadigit{3}}x{\isacharunderscore}{\kern0pt}trc{\isachardot}{\kern0pt}c{\isadigit{3}}x{\isacharunderscore}{\kern0pt}riCO}\ {\isacharbraceleft}{\kern0pt}{\isadigit{1}}{\isadigit{0}}{\isacharcomma}{\kern0pt}\ {\isadigit{1}}{\isadigit{1}}{\isacharbraceright}{\kern0pt}\ \isaconst{lvnAr}\ {\isacharparenleft}{\kern0pt}\isaconst{lvgAnte}\ \isafree{Rv}\ {\isacharparenleft}{\kern0pt}\isaconst{lvgKU}\ \isafree{Rv}{\isacharparenright}{\kern0pt}\ {\isacharparenleft}{\kern0pt}\isaconst{lvgKH}\ \isafree{Rv}{\isacharparenright}{\kern0pt}{\isacharparenright}{\kern0pt}\ \isavar{bd}\ {\isacharparenleft}{\kern0pt}\isaconst{c{\isadigit{3}}xPhi}\ {\isacharparenleft}{\kern0pt}\isaconst{lvgS}\ \isafree{Rv}\ {\isacharparenleft}{\kern0pt}\isaconst{lvgKU}\ \isafree{Rv}{\isacharparenright}{\kern0pt}\ {\isacharparenleft}{\kern0pt}\isaconst{lvgKH}\ \isafree{Rv}{\isacharparenright}{\kern0pt}\ {\isacharparenleft}{\kern0pt}\isactrlbold n\isavar{a}{\isacharparenright}{\kern0pt}\ {\isacharparenleft}{\kern0pt}\isactrlbold n\isavar{a}{\isacharparenright}{\kern0pt}{\isacharparenright}{\kern0pt}{\isacharparenright}{\kern0pt}\ {\isacharparenleft}{\kern0pt}\isaconst{lvgS}\ \isafree{Rv}\ {\isacharparenleft}{\kern0pt}\isaconst{lvgKU}\ \isafree{Rv}{\isacharparenright}{\kern0pt}\ {\isacharparenleft}{\kern0pt}\isaconst{lvgKH}\ \isafree{Rv}{\isacharparenright}{\kern0pt}\ {\isacharparenleft}{\kern0pt}\isactrlbold n\isavar{a}{\isacharparenright}{\kern0pt}\ {\isacharparenleft}{\kern0pt}\isactrlbold n\isavar{a}{\isacharparenright}{\kern0pt}{\isacharparenright}{\kern0pt}{\isasymrbrakk}\ {\isasymLongrightarrow}\ \isaconst{prf{\isacharunderscore}{\kern0pt}derives{\isachardot}{\kern0pt}entails}\ {\isacharparenleft}{\kern0pt}\isaconst{sri{\isacharunderscore}{\kern0pt}host{\isachardot}{\kern0pt}sri{\isacharunderscore}{\kern0pt}derives}\ {\isacharbraceleft}{\kern0pt}{\isadigit{1}}{\isadigit{0}}{\isacharcomma}{\kern0pt}\ {\isadigit{1}}{\isadigit{1}}{\isacharbraceright}{\kern0pt}\ \isaconst{lvnAr}\ {\isacharparenleft}{\kern0pt}\isaconst{lvgAnte}\ \isafree{Rv}\ {\isacharparenleft}{\kern0pt}\isaconst{lvgKU}\ \isafree{Rv}{\isacharparenright}{\kern0pt}\ {\isacharparenleft}{\kern0pt}\isaconst{lvgKH}\ \isafree{Rv}{\isacharparenright}{\kern0pt}{\isacharparenright}{\kern0pt}\ {\isacharparenleft}{\kern0pt}\isaconst{sri{\isacharunderscore}{\kern0pt}tab{\isachardot}{\kern0pt}sgf{\isacharunderscore}{\kern0pt}gfix}\ {\isacharbraceleft}{\kern0pt}{\isadigit{1}}{\isadigit{0}}{\isacharcomma}{\kern0pt}\ {\isadigit{1}}{\isadigit{1}}{\isacharbraceright}{\kern0pt}\ \isaconst{lvnAr}{\isacharparenright}{\kern0pt}\ \isavar{bd}{\isacharparenright}{\kern0pt}\ {\isasymemptyset}\ {\isacharparenleft}{\kern0pt}\isaconst{lvgCon}\ \isafree{Rv}\ \isavar{a}{\isacharparenright}{\kern0pt}}%
}%
\SNIP{SIGA-Paper-Statements:thm:lcx-CO-0}{%
\isakeywordONE{thm}\isamarkupfalse%
\ lcx{\isacharunderscore}{\kern0pt}CO%
\isanewline%
}%
\SNIP{SIGA-Paper-Statements:thm:lcx-CO-1}{%
\isa{{\isasymlbrakk}\isaconst{lvgAccLaw}\ \isafree{Rv}{\isacharsemicolon}{\kern0pt}\ \isaconst{lvgb}\ \isafree{Rv}\ \isafree{Ltv}{\isacharsemicolon}{\kern0pt}\ \isaconst{lvgOK}\ \isafree{Rv}\ \isavar{bd}\ \isavar{a}{\isasymrbrakk}\ {\isasymLongrightarrow}\ \isaconst{c{\isadigit{3}}x{\isacharunderscore}{\kern0pt}trc{\isachardot}{\kern0pt}c{\isadigit{3}}x{\isacharunderscore}{\kern0pt}riCO}\ {\isacharbraceleft}{\kern0pt}{\isadigit{1}}{\isadigit{0}}{\isacharcomma}{\kern0pt}\ {\isadigit{1}}{\isadigit{1}}{\isacharbraceright}{\kern0pt}\ \isaconst{lvnAr}\ {\isacharparenleft}{\kern0pt}\isaconst{lvgAnte}\ \isafree{Rv}\ {\isacharparenleft}{\kern0pt}\isaconst{lvgKU}\ \isafree{Rv}{\isacharparenright}{\kern0pt}\ {\isacharparenleft}{\kern0pt}\isaconst{lvgKH}\ \isafree{Rv}{\isacharparenright}{\kern0pt}{\isacharparenright}{\kern0pt}\ \isavar{bd}\ {\isacharparenleft}{\kern0pt}\isaconst{c{\isadigit{3}}xPhi}\ {\isacharparenleft}{\kern0pt}\isaconst{lvgS}\ \isafree{Rv}\ {\isacharparenleft}{\kern0pt}\isaconst{lvgKU}\ \isafree{Rv}{\isacharparenright}{\kern0pt}\ {\isacharparenleft}{\kern0pt}\isaconst{lvgKH}\ \isafree{Rv}{\isacharparenright}{\kern0pt}\ {\isacharparenleft}{\kern0pt}\isactrlbold n\isavar{a}{\isacharparenright}{\kern0pt}\ {\isacharparenleft}{\kern0pt}\isactrlbold n\isavar{a}{\isacharparenright}{\kern0pt}{\isacharparenright}{\kern0pt}{\isacharparenright}{\kern0pt}\ {\isacharparenleft}{\kern0pt}\isaconst{lvgS}\ \isafree{Rv}\ {\isacharparenleft}{\kern0pt}\isaconst{lvgKU}\ \isafree{Rv}{\isacharparenright}{\kern0pt}\ {\isacharparenleft}{\kern0pt}\isaconst{lvgKH}\ \isafree{Rv}{\isacharparenright}{\kern0pt}\ {\isacharparenleft}{\kern0pt}\isactrlbold n\isavar{a}{\isacharparenright}{\kern0pt}\ {\isacharparenleft}{\kern0pt}\isactrlbold n\isavar{a}{\isacharparenright}{\kern0pt}{\isacharparenright}{\kern0pt}}%
}%
\SNIP{SIGA-Paper-Statements:thm:lcx-X-0}{%
\isakeywordONE{thm}\isamarkupfalse%
\ lcx{\isacharunderscore}{\kern0pt}X%
\isanewline%
}%
\SNIP{SIGA-Paper-Statements:thm:lcx-X-1}{%
\isa{{\isasymlbrakk}\isaconst{lvgAccLaw}\ \isafree{Rv}{\isacharsemicolon}{\kern0pt}\ \isaconst{lvgb}\ \isafree{Rv}\ \isafree{Ltv}{\isacharsemicolon}{\kern0pt}\ \isaconst{lvgOK}\ \isafree{Rv}\ \isavar{bd}\ \isavar{a}{\isacharsemicolon}{\kern0pt}\ \isaconst{wfcW}\ {\isacharparenleft}{\kern0pt}\isaconst{wftx}\ {\isacharbraceleft}{\kern0pt}{\isadigit{1}}{\isadigit{0}}{\isacharcomma}{\kern0pt}\ {\isadigit{1}}{\isadigit{1}}{\isacharbraceright}{\kern0pt}{\isacharparenright}{\kern0pt}\ \isavar{{\isasymDelta}}{\isacharsemicolon}{\kern0pt}\ \isaconst{wft}\ \isavar{w}{\isacharsemicolon}{\kern0pt}\ \isaconst{wft}\ \isavar{c}{\isacharsemicolon}{\kern0pt}\ \isaconst{prf{\isacharunderscore}{\kern0pt}derives{\isachardot}{\kern0pt}entails}\ {\isacharparenleft}{\kern0pt}\isaconst{sri{\isacharunderscore}{\kern0pt}host{\isachardot}{\kern0pt}sri{\isacharunderscore}{\kern0pt}derives}\ {\isacharbraceleft}{\kern0pt}{\isadigit{1}}{\isadigit{0}}{\isacharcomma}{\kern0pt}\ {\isadigit{1}}{\isadigit{1}}{\isacharbraceright}{\kern0pt}\ \isaconst{lvnAr}\ {\isacharparenleft}{\kern0pt}\isaconst{lvgAnte}\ \isafree{Rv}\ {\isacharparenleft}{\kern0pt}\isaconst{lvgKU}\ \isafree{Rv}{\isacharparenright}{\kern0pt}\ {\isacharparenleft}{\kern0pt}\isaconst{lvgKH}\ \isafree{Rv}{\isacharparenright}{\kern0pt}{\isacharparenright}{\kern0pt}\ {\isacharparenleft}{\kern0pt}\isaconst{sri{\isacharunderscore}{\kern0pt}tab{\isachardot}{\kern0pt}sgf{\isacharunderscore}{\kern0pt}gfix}\ {\isacharbraceleft}{\kern0pt}{\isadigit{1}}{\isadigit{0}}{\isacharcomma}{\kern0pt}\ {\isadigit{1}}{\isadigit{1}}{\isacharbraceright}{\kern0pt}\ \isaconst{lvnAr}{\isacharparenright}{\kern0pt}\ \isavar{bd}{\isacharparenright}{\kern0pt}\ \isavar{{\isasymDelta}}\ {\isacharparenleft}{\kern0pt}\isavar{w}\ \isactrlbold N{\isacharparenright}{\kern0pt}{\isacharsemicolon}{\kern0pt}\ \isaconst{prf{\isacharunderscore}{\kern0pt}derives{\isachardot}{\kern0pt}entails}\ {\isacharparenleft}{\kern0pt}\isaconst{sri{\isacharunderscore}{\kern0pt}host{\isachardot}{\kern0pt}sri{\isacharunderscore}{\kern0pt}derives}\ {\isacharbraceleft}{\kern0pt}{\isadigit{1}}{\isadigit{0}}{\isacharcomma}{\kern0pt}\ {\isadigit{1}}{\isadigit{1}}{\isacharbraceright}{\kern0pt}\ \isaconst{lvnAr}\ {\isacharparenleft}{\kern0pt}\isaconst{lvgAnte}\ \isafree{Rv}\ {\isacharparenleft}{\kern0pt}\isaconst{lvgKU}\ \isafree{Rv}{\isacharparenright}{\kern0pt}\ {\isacharparenleft}{\kern0pt}\isaconst{lvgKH}\ \isafree{Rv}{\isacharparenright}{\kern0pt}{\isacharparenright}{\kern0pt}\ {\isacharparenleft}{\kern0pt}\isaconst{sri{\isacharunderscore}{\kern0pt}tab{\isachardot}{\kern0pt}sgf{\isacharunderscore}{\kern0pt}gfix}\ {\isacharbraceleft}{\kern0pt}{\isadigit{1}}{\isadigit{0}}{\isacharcomma}{\kern0pt}\ {\isadigit{1}}{\isadigit{1}}{\isacharbraceright}{\kern0pt}\ \isaconst{lvnAr}{\isacharparenright}{\kern0pt}\ \isavar{bd}{\isacharparenright}{\kern0pt}\ \isavar{{\isasymDelta}}\ {\isacharparenleft}{\kern0pt}\isavar{c}\ \isactrlbold N{\isacharparenright}{\kern0pt}{\isacharsemicolon}{\kern0pt}\ \isaconst{prf{\isacharunderscore}{\kern0pt}derives{\isachardot}{\kern0pt}entails}\ {\isacharparenleft}{\kern0pt}\isaconst{sri{\isacharunderscore}{\kern0pt}host{\isachardot}{\kern0pt}sri{\isacharunderscore}{\kern0pt}derives}\ {\isacharbraceleft}{\kern0pt}{\isadigit{1}}{\isadigit{0}}{\isacharcomma}{\kern0pt}\ {\isadigit{1}}{\isadigit{1}}{\isacharbraceright}{\kern0pt}\ \isaconst{lvnAr}\ {\isacharparenleft}{\kern0pt}\isaconst{lvgAnte}\ \isafree{Rv}\ {\isacharparenleft}{\kern0pt}\isaconst{lvgKU}\ \isafree{Rv}{\isacharparenright}{\kern0pt}\ {\isacharparenleft}{\kern0pt}\isaconst{lvgKH}\ \isafree{Rv}{\isacharparenright}{\kern0pt}{\isacharparenright}{\kern0pt}\ {\isacharparenleft}{\kern0pt}\isaconst{sri{\isacharunderscore}{\kern0pt}tab{\isachardot}{\kern0pt}sgf{\isacharunderscore}{\kern0pt}gfix}\ {\isacharbraceleft}{\kern0pt}{\isadigit{1}}{\isadigit{0}}{\isacharcomma}{\kern0pt}\ {\isadigit{1}}{\isadigit{1}}{\isacharbraceright}{\kern0pt}\ \isaconst{lvnAr}{\isacharparenright}{\kern0pt}\ \isavar{bd}{\isacharparenright}{\kern0pt}\ \isavar{{\isasymDelta}}\ {\isacharparenleft}{\kern0pt}\isaconst{lvgT}\ \isafree{Rv}\ {\isacharparenleft}{\kern0pt}\isaconst{lvgKU}\ \isafree{Rv}{\isacharparenright}{\kern0pt}\ {\isacharparenleft}{\kern0pt}\isaconst{lvgKH}\ \isafree{Rv}{\isacharparenright}{\kern0pt}\ \isavar{a}\ \isactrlbold {\isasymcdot}\ \isaconst{lvw{\isacharunderscore}{\kern0pt}GPg}\ \isafree{Rv}\ \isavar{w}\ \isavar{c}{\isacharparenright}{\kern0pt}{\isasymrbrakk}\ {\isasymLongrightarrow}\ \isaconst{prf{\isacharunderscore}{\kern0pt}derives{\isachardot}{\kern0pt}entails}\ {\isacharparenleft}{\kern0pt}\isaconst{sri{\isacharunderscore}{\kern0pt}host{\isachardot}{\kern0pt}sri{\isacharunderscore}{\kern0pt}derives}\ {\isacharbraceleft}{\kern0pt}{\isadigit{1}}{\isadigit{0}}{\isacharcomma}{\kern0pt}\ {\isadigit{1}}{\isadigit{1}}{\isacharbraceright}{\kern0pt}\ \isaconst{lvnAr}\ {\isacharparenleft}{\kern0pt}\isaconst{lvgAnte}\ \isafree{Rv}\ {\isacharparenleft}{\kern0pt}\isaconst{lvgKU}\ \isafree{Rv}{\isacharparenright}{\kern0pt}\ {\isacharparenleft}{\kern0pt}\isaconst{lvgKH}\ \isafree{Rv}{\isacharparenright}{\kern0pt}{\isacharparenright}{\kern0pt}\ {\isacharparenleft}{\kern0pt}\isaconst{sri{\isacharunderscore}{\kern0pt}tab{\isachardot}{\kern0pt}sgf{\isacharunderscore}{\kern0pt}gfix}\ {\isacharbraceleft}{\kern0pt}{\isadigit{1}}{\isadigit{0}}{\isacharcomma}{\kern0pt}\ {\isadigit{1}}{\isadigit{1}}{\isacharbraceright}{\kern0pt}\ \isaconst{lvnAr}{\isacharparenright}{\kern0pt}\ \isavar{bd}{\isacharparenright}{\kern0pt}\ \isavar{{\isasymDelta}}\ {\isacharparenleft}{\kern0pt}\isaconst{lvgTO}\ \isafree{Rv}\ {\isacharparenleft}{\kern0pt}\isaconst{lvgKU}\ \isafree{Rv}{\isacharparenright}{\kern0pt}\ {\isacharparenleft}{\kern0pt}\isaconst{lvgKH}\ \isafree{Rv}{\isacharparenright}{\kern0pt}\ \isavar{w}\ \isactrlbold {\isasymcdot}\ \isavar{c}{\isacharparenright}{\kern0pt}}%
}%
\SNIP{SIGA-Paper-Statements:thm:lcx-conj-in-0}{%
\isakeywordONE{thm}\isamarkupfalse%
\ lcx{\isacharunderscore}{\kern0pt}conj{\isacharunderscore}{\kern0pt}in%
\isanewline%
}%
\SNIP{SIGA-Paper-Statements:thm:lcx-conj-in-1}{%
\isa{{\isasymlbrakk}\isaconst{lvgAccLaw}\ \isafree{Rv}{\isacharsemicolon}{\kern0pt}\ \isaconst{lvgb}\ \isafree{Rv}\ \isafree{Ltv}{\isacharsemicolon}{\kern0pt}\ \isaconst{lvgOK}\ \isafree{Rv}\ \isavar{bd}\ \isavar{a}{\isacharsemicolon}{\kern0pt}\ \isaconst{wfcW}\ {\isacharparenleft}{\kern0pt}\isaconst{wftx}\ {\isacharbraceleft}{\kern0pt}{\isadigit{1}}{\isadigit{0}}{\isacharcomma}{\kern0pt}\ {\isadigit{1}}{\isadigit{1}}{\isacharbraceright}{\kern0pt}{\isacharparenright}{\kern0pt}\ \isavar{{\isasymTheta}}{\isacharsemicolon}{\kern0pt}\ \isaconst{wft}\ \isavar{w}{\isacharsemicolon}{\kern0pt}\ \isaconst{wft}\ \isavar{x}{\isacharsemicolon}{\kern0pt}\ \isaconst{prf{\isacharunderscore}{\kern0pt}derives{\isachardot}{\kern0pt}entails}\ {\isacharparenleft}{\kern0pt}\isaconst{sri{\isacharunderscore}{\kern0pt}host{\isachardot}{\kern0pt}sri{\isacharunderscore}{\kern0pt}derives}\ {\isacharbraceleft}{\kern0pt}{\isadigit{1}}{\isadigit{0}}{\isacharcomma}{\kern0pt}\ {\isadigit{1}}{\isadigit{1}}{\isacharbraceright}{\kern0pt}\ \isaconst{lvnAr}\ {\isacharparenleft}{\kern0pt}\isaconst{lvgAnte}\ \isafree{Rv}\ {\isacharparenleft}{\kern0pt}\isaconst{lvgKU}\ \isafree{Rv}{\isacharparenright}{\kern0pt}\ {\isacharparenleft}{\kern0pt}\isaconst{lvgKH}\ \isafree{Rv}{\isacharparenright}{\kern0pt}{\isacharparenright}{\kern0pt}\ {\isacharparenleft}{\kern0pt}\isaconst{sri{\isacharunderscore}{\kern0pt}tab{\isachardot}{\kern0pt}sgf{\isacharunderscore}{\kern0pt}gfix}\ {\isacharbraceleft}{\kern0pt}{\isadigit{1}}{\isadigit{0}}{\isacharcomma}{\kern0pt}\ {\isadigit{1}}{\isadigit{1}}{\isacharbraceright}{\kern0pt}\ \isaconst{lvnAr}{\isacharparenright}{\kern0pt}\ \isavar{bd}{\isacharparenright}{\kern0pt}\ \isavar{{\isasymTheta}}\ {\isacharparenleft}{\kern0pt}\isavar{w}\ \isactrlbold N{\isacharparenright}{\kern0pt}{\isacharsemicolon}{\kern0pt}\ \isaconst{prf{\isacharunderscore}{\kern0pt}derives{\isachardot}{\kern0pt}entails}\ {\isacharparenleft}{\kern0pt}\isaconst{sri{\isacharunderscore}{\kern0pt}host{\isachardot}{\kern0pt}sri{\isacharunderscore}{\kern0pt}derives}\ {\isacharbraceleft}{\kern0pt}{\isadigit{1}}{\isadigit{0}}{\isacharcomma}{\kern0pt}\ {\isadigit{1}}{\isadigit{1}}{\isacharbraceright}{\kern0pt}\ \isaconst{lvnAr}\ {\isacharparenleft}{\kern0pt}\isaconst{lvgAnte}\ \isafree{Rv}\ {\isacharparenleft}{\kern0pt}\isaconst{lvgKU}\ \isafree{Rv}{\isacharparenright}{\kern0pt}\ {\isacharparenleft}{\kern0pt}\isaconst{lvgKH}\ \isafree{Rv}{\isacharparenright}{\kern0pt}{\isacharparenright}{\kern0pt}\ {\isacharparenleft}{\kern0pt}\isaconst{sri{\isacharunderscore}{\kern0pt}tab{\isachardot}{\kern0pt}sgf{\isacharunderscore}{\kern0pt}gfix}\ {\isacharbraceleft}{\kern0pt}{\isadigit{1}}{\isadigit{0}}{\isacharcomma}{\kern0pt}\ {\isadigit{1}}{\isadigit{1}}{\isacharbraceright}{\kern0pt}\ \isaconst{lvnAr}{\isacharparenright}{\kern0pt}\ \isavar{bd}{\isacharparenright}{\kern0pt}\ \isavar{{\isasymTheta}}\ {\isacharparenleft}{\kern0pt}\isavar{x}\ \isactrlbold N{\isacharparenright}{\kern0pt}{\isacharsemicolon}{\kern0pt}\ \isaconst{prf{\isacharunderscore}{\kern0pt}derives{\isachardot}{\kern0pt}entails}\ {\isacharparenleft}{\kern0pt}\isaconst{sri{\isacharunderscore}{\kern0pt}host{\isachardot}{\kern0pt}sri{\isacharunderscore}{\kern0pt}derives}\ {\isacharbraceleft}{\kern0pt}{\isadigit{1}}{\isadigit{0}}{\isacharcomma}{\kern0pt}\ {\isadigit{1}}{\isadigit{1}}{\isacharbraceright}{\kern0pt}\ \isaconst{lvnAr}\ {\isacharparenleft}{\kern0pt}\isaconst{lvgAnte}\ \isafree{Rv}\ {\isacharparenleft}{\kern0pt}\isaconst{lvgKU}\ \isafree{Rv}{\isacharparenright}{\kern0pt}\ {\isacharparenleft}{\kern0pt}\isaconst{lvgKH}\ \isafree{Rv}{\isacharparenright}{\kern0pt}{\isacharparenright}{\kern0pt}\ {\isacharparenleft}{\kern0pt}\isaconst{sri{\isacharunderscore}{\kern0pt}tab{\isachardot}{\kern0pt}sgf{\isacharunderscore}{\kern0pt}gfix}\ {\isacharbraceleft}{\kern0pt}{\isadigit{1}}{\isadigit{0}}{\isacharcomma}{\kern0pt}\ {\isadigit{1}}{\isadigit{1}}{\isacharbraceright}{\kern0pt}\ \isaconst{lvnAr}{\isacharparenright}{\kern0pt}\ \isavar{bd}{\isacharparenright}{\kern0pt}\ \isavar{{\isasymTheta}}\ {\isacharparenleft}{\kern0pt}\isafree{Rv}\ \isactrlbold {\isasymcdot}\ \isavar{w}\ \isactrlbold {\isasymcdot}\ {\isacharparenleft}{\kern0pt}\isactrlbold n\isavar{a}{\isacharparenright}{\kern0pt}{\isacharparenright}{\kern0pt}{\isacharsemicolon}{\kern0pt}\ \isaconst{prf{\isacharunderscore}{\kern0pt}derives{\isachardot}{\kern0pt}entails}\ {\isacharparenleft}{\kern0pt}\isaconst{sri{\isacharunderscore}{\kern0pt}host{\isachardot}{\kern0pt}sri{\isacharunderscore}{\kern0pt}derives}\ {\isacharbraceleft}{\kern0pt}{\isadigit{1}}{\isadigit{0}}{\isacharcomma}{\kern0pt}\ {\isadigit{1}}{\isadigit{1}}{\isacharbraceright}{\kern0pt}\ \isaconst{lvnAr}\ {\isacharparenleft}{\kern0pt}\isaconst{lvgAnte}\ \isafree{Rv}\ {\isacharparenleft}{\kern0pt}\isaconst{lvgKU}\ \isafree{Rv}{\isacharparenright}{\kern0pt}\ {\isacharparenleft}{\kern0pt}\isaconst{lvgKH}\ \isafree{Rv}{\isacharparenright}{\kern0pt}{\isacharparenright}{\kern0pt}\ {\isacharparenleft}{\kern0pt}\isaconst{sri{\isacharunderscore}{\kern0pt}tab{\isachardot}{\kern0pt}sgf{\isacharunderscore}{\kern0pt}gfix}\ {\isacharbraceleft}{\kern0pt}{\isadigit{1}}{\isadigit{0}}{\isacharcomma}{\kern0pt}\ {\isadigit{1}}{\isadigit{1}}{\isacharbraceright}{\kern0pt}\ \isaconst{lvnAr}{\isacharparenright}{\kern0pt}\ \isavar{bd}{\isacharparenright}{\kern0pt}\ \isavar{{\isasymTheta}}\ {\isacharparenleft}{\kern0pt}\isaconst{sri{\isacharunderscore}{\kern0pt}acc}\ \isafree{Rv}\ \isactrlbold {\isasymcdot}\ \isavar{w}{\isacharparenright}{\kern0pt}{\isacharsemicolon}{\kern0pt}\ \isaconst{prf{\isacharunderscore}{\kern0pt}derives{\isachardot}{\kern0pt}entails}\ {\isacharparenleft}{\kern0pt}\isaconst{sri{\isacharunderscore}{\kern0pt}host{\isachardot}{\kern0pt}sri{\isacharunderscore}{\kern0pt}derives}\ {\isacharbraceleft}{\kern0pt}{\isadigit{1}}{\isadigit{0}}{\isacharcomma}{\kern0pt}\ {\isadigit{1}}{\isadigit{1}}{\isacharbraceright}{\kern0pt}\ \isaconst{lvnAr}\ {\isacharparenleft}{\kern0pt}\isaconst{lvgAnte}\ \isafree{Rv}\ {\isacharparenleft}{\kern0pt}\isaconst{lvgKU}\ \isafree{Rv}{\isacharparenright}{\kern0pt}\ {\isacharparenleft}{\kern0pt}\isaconst{lvgKH}\ \isafree{Rv}{\isacharparenright}{\kern0pt}{\isacharparenright}{\kern0pt}\ {\isacharparenleft}{\kern0pt}\isaconst{sri{\isacharunderscore}{\kern0pt}tab{\isachardot}{\kern0pt}sgf{\isacharunderscore}{\kern0pt}gfix}\ {\isacharbraceleft}{\kern0pt}{\isadigit{1}}{\isadigit{0}}{\isacharcomma}{\kern0pt}\ {\isadigit{1}}{\isadigit{1}}{\isacharbraceright}{\kern0pt}\ \isaconst{lvnAr}{\isacharparenright}{\kern0pt}\ \isavar{bd}{\isacharparenright}{\kern0pt}\ \isavar{{\isasymTheta}}\ {\isacharparenleft}{\kern0pt}\isaconst{lvgTO}\ \isafree{Rv}\ {\isacharparenleft}{\kern0pt}\isaconst{lvgKU}\ \isafree{Rv}{\isacharparenright}{\kern0pt}\ {\isacharparenleft}{\kern0pt}\isaconst{lvgKH}\ \isafree{Rv}{\isacharparenright}{\kern0pt}\ \isavar{w}\ \isactrlbold {\isasymcdot}\ \isavar{x}{\isacharparenright}{\kern0pt}{\isasymrbrakk}\ {\isasymLongrightarrow}\ \isaconst{prf{\isacharunderscore}{\kern0pt}derives{\isachardot}{\kern0pt}entails}\ {\isacharparenleft}{\kern0pt}\isaconst{sri{\isacharunderscore}{\kern0pt}host{\isachardot}{\kern0pt}sri{\isacharunderscore}{\kern0pt}derives}\ {\isacharbraceleft}{\kern0pt}{\isadigit{1}}{\isadigit{0}}{\isacharcomma}{\kern0pt}\ {\isadigit{1}}{\isadigit{1}}{\isacharbraceright}{\kern0pt}\ \isaconst{lvnAr}\ {\isacharparenleft}{\kern0pt}\isaconst{lvgAnte}\ \isafree{Rv}\ {\isacharparenleft}{\kern0pt}\isaconst{lvgKU}\ \isafree{Rv}{\isacharparenright}{\kern0pt}\ {\isacharparenleft}{\kern0pt}\isaconst{lvgKH}\ \isafree{Rv}{\isacharparenright}{\kern0pt}{\isacharparenright}{\kern0pt}\ {\isacharparenleft}{\kern0pt}\isaconst{sri{\isacharunderscore}{\kern0pt}tab{\isachardot}{\kern0pt}sgf{\isacharunderscore}{\kern0pt}gfix}\ {\isacharbraceleft}{\kern0pt}{\isadigit{1}}{\isadigit{0}}{\isacharcomma}{\kern0pt}\ {\isadigit{1}}{\isadigit{1}}{\isacharbraceright}{\kern0pt}\ \isaconst{lvnAr}{\isacharparenright}{\kern0pt}\ \isavar{bd}{\isacharparenright}{\kern0pt}\ \isavar{{\isasymTheta}}\ {\isacharparenleft}{\kern0pt}\isaconst{lvgTO}\ \isafree{Rv}\ {\isacharparenleft}{\kern0pt}\isaconst{lvgKU}\ \isafree{Rv}{\isacharparenright}{\kern0pt}\ {\isacharparenleft}{\kern0pt}\isaconst{lvgKH}\ \isafree{Rv}{\isacharparenright}{\kern0pt}\ \isavar{w}\ \isactrlbold {\isasymcdot}\ \isaconst{trP}\ \isactrlbold {\isadigit{0}}\ {\isacharparenleft}{\kern0pt}\isaconst{lvnAU}\ {\isacharparenleft}{\kern0pt}\isaconst{lvgKU}\ \isafree{Rv}{\isacharparenright}{\kern0pt}\ {\isacharbrackleft}{\kern0pt}\isavar{w}{\isacharcomma}{\kern0pt}\ \isavar{x}{\isacharbrackright}{\kern0pt}{\isacharparenright}{\kern0pt}\ {\isacharparenleft}{\kern0pt}\isactrlbold n\isaconst{Suc}\ {\isadigit{0}}{\isacharparenright}{\kern0pt}{\isacharparenright}{\kern0pt}}%
}%
\SNIP{SIGA-Paper-Statements:thm:lcl-Con0g-0}{%
\isakeywordONE{thm}\isamarkupfalse%
\ lcl{\isacharunderscore}{\kern0pt}Con{\isadigit{0}}g%
\isanewline%
}%
\SNIP{SIGA-Paper-Statements:thm:lcl-Con0g-1}{%
\isa{\isaconst{lvgAccLaw}\ \isafree{Rv}\ {\isasymLongrightarrow}\ \isaconst{prf{\isacharunderscore}{\kern0pt}derives{\isachardot}{\kern0pt}entails}\ {\isacharparenleft}{\kern0pt}\isaconst{sri{\isacharunderscore}{\kern0pt}host{\isachardot}{\kern0pt}sri{\isacharunderscore}{\kern0pt}derives}\ {\isacharbraceleft}{\kern0pt}{\isadigit{1}}{\isadigit{0}}{\isacharcomma}{\kern0pt}\ {\isadigit{1}}{\isadigit{1}}{\isacharbraceright}{\kern0pt}\ \isaconst{lvnAr}\ {\isacharparenleft}{\kern0pt}\isaconst{lvgAnte}\ \isafree{Rv}\ {\isacharparenleft}{\kern0pt}\isaconst{lvgKU}\ \isafree{Rv}{\isacharparenright}{\kern0pt}\ {\isacharparenleft}{\kern0pt}\isaconst{lvgKH}\ \isafree{Rv}{\isacharparenright}{\kern0pt}{\isacharparenright}{\kern0pt}\ {\isacharparenleft}{\kern0pt}\isaconst{sri{\isacharunderscore}{\kern0pt}tab{\isachardot}{\kern0pt}sgf{\isacharunderscore}{\kern0pt}gfix}\ {\isacharbraceleft}{\kern0pt}{\isadigit{1}}{\isadigit{0}}{\isacharcomma}{\kern0pt}\ {\isadigit{1}}{\isadigit{1}}{\isacharbraceright}{\kern0pt}\ \isaconst{lvnAr}{\isacharparenright}{\kern0pt}\ {\isacharparenleft}{\kern0pt}{\isasymlambda}{\isacharunderscore}{\kern0pt}\ {\isacharunderscore}{\kern0pt}{\isachardot}{\kern0pt}\ {\isacharbrackleft}{\kern0pt}{\isacharbrackright}{\kern0pt}{\isacharparenright}{\kern0pt}{\isacharparenright}{\kern0pt}\ {\isasymemptyset}\ {\isacharparenleft}{\kern0pt}\isaconst{lvgCon}\ \isafree{Rv}\ \isavar{a}{\isacharparenright}{\kern0pt}}%
}%
\SNIP{SIGA-Paper-Statements:thm:lcl-COg-0}{%
\isakeywordONE{thm}\isamarkupfalse%
\ lcl{\isacharunderscore}{\kern0pt}COg%
\isanewline%
}%
\SNIP{SIGA-Paper-Statements:thm:lcl-COg-1}{%
\isa{\isaconst{lvgAccLaw}\ \isafree{Rv}\ {\isasymLongrightarrow}\ \isaconst{c{\isadigit{3}}x{\isacharunderscore}{\kern0pt}trc{\isachardot}{\kern0pt}c{\isadigit{3}}x{\isacharunderscore}{\kern0pt}riCO}\ {\isacharbraceleft}{\kern0pt}{\isadigit{1}}{\isadigit{0}}{\isacharcomma}{\kern0pt}\ {\isadigit{1}}{\isadigit{1}}{\isacharbraceright}{\kern0pt}\ \isaconst{lvnAr}\ {\isacharparenleft}{\kern0pt}\isaconst{lvgAnte}\ \isafree{Rv}\ {\isacharparenleft}{\kern0pt}\isaconst{lvgKU}\ \isafree{Rv}{\isacharparenright}{\kern0pt}\ {\isacharparenleft}{\kern0pt}\isaconst{lvgKH}\ \isafree{Rv}{\isacharparenright}{\kern0pt}{\isacharparenright}{\kern0pt}\ {\isacharparenleft}{\kern0pt}{\isasymlambda}{\isacharunderscore}{\kern0pt}\ {\isacharunderscore}{\kern0pt}{\isachardot}{\kern0pt}\ {\isacharbrackleft}{\kern0pt}{\isacharbrackright}{\kern0pt}{\isacharparenright}{\kern0pt}\ {\isacharparenleft}{\kern0pt}\isaconst{c{\isadigit{3}}xPhi}\ {\isacharparenleft}{\kern0pt}\isaconst{lvgS}\ \isafree{Rv}\ {\isacharparenleft}{\kern0pt}\isaconst{lvgKU}\ \isafree{Rv}{\isacharparenright}{\kern0pt}\ {\isacharparenleft}{\kern0pt}\isaconst{lvgKH}\ \isafree{Rv}{\isacharparenright}{\kern0pt}\ {\isacharparenleft}{\kern0pt}\isactrlbold n\isavar{a}{\isacharparenright}{\kern0pt}\ {\isacharparenleft}{\kern0pt}\isactrlbold n\isavar{a}{\isacharparenright}{\kern0pt}{\isacharparenright}{\kern0pt}{\isacharparenright}{\kern0pt}\ {\isacharparenleft}{\kern0pt}\isaconst{lvgS}\ \isafree{Rv}\ {\isacharparenleft}{\kern0pt}\isaconst{lvgKU}\ \isafree{Rv}{\isacharparenright}{\kern0pt}\ {\isacharparenleft}{\kern0pt}\isaconst{lvgKH}\ \isafree{Rv}{\isacharparenright}{\kern0pt}\ {\isacharparenleft}{\kern0pt}\isactrlbold n\isavar{a}{\isacharparenright}{\kern0pt}\ {\isacharparenleft}{\kern0pt}\isactrlbold n\isavar{a}{\isacharparenright}{\kern0pt}{\isacharparenright}{\kern0pt}}%
}%
\SNIP{SIGA-Paper-Statements:context:rga+70-0}{%
\isakeywordONE{context}\isamarkupfalse%
\ rga%
}%
\SNIP{SIGA-Paper-Statements:thm:tc0-tc-def-0}{%
\isakeywordONE{thm}\isamarkupfalse%
\ tc{\isadigit{0}}{\isacharunderscore}{\kern0pt}tc{\isacharunderscore}{\kern0pt}def%
\isanewline%
}%
\SNIP{SIGA-Paper-Statements:thm:tc0-tc-def-1}{%
\isa{\isaconst{tc{\isadigit{0}}{\isacharunderscore}{\kern0pt}tc}\ \isavar{u}\ \isavar{c}\ {\isasymequiv}\ \isaconst{cpPair}\ {\isacharparenleft}{\kern0pt}\isactrlbold n\isaconst{Suc}\ {\isadigit{0}}{\isacharparenright}{\kern0pt}\ {\isacharparenleft}{\kern0pt}\isaconst{cpPair}\ \isavar{u}\ \isavar{c}{\isacharparenright}{\kern0pt}}%
}%
\SNIP{SIGA-Paper-Statements:thm:tc0-W-def-0}{%
\isakeywordONE{thm}\isamarkupfalse%
\ tc{\isadigit{0}}{\isacharunderscore}{\kern0pt}W{\isacharunderscore}{\kern0pt}def%
\isanewline%
}%
\SNIP{SIGA-Paper-Statements:thm:tc0-W-def-1}{%
\isa{\isaconst{tc{\isadigit{0}}{\isacharunderscore}{\kern0pt}W}\ \isavar{c}\ \isavar{y}\ {\isasymequiv}\ \isaconst{trP}\ \isactrlbold {\isadigit{0}}\ {\isacharparenleft}{\kern0pt}\isaconst{bsubC}\ {\isacharparenleft}{\kern0pt}\isaconst{trNumC}\ \isavar{y}{\isacharparenright}{\kern0pt}\ \isavar{c}{\isacharparenright}{\kern0pt}\ {\isacharparenleft}{\kern0pt}\isactrlbold n\isaconst{Suc}\ {\isadigit{0}}{\isacharparenright}{\kern0pt}}%
}%
\SNIP{SIGA-Paper-Statements:thm:tc0-cS-def-0}{%
\isakeywordONE{thm}\isamarkupfalse%
\ tc{\isadigit{0}}{\isacharunderscore}{\kern0pt}cS{\isacharunderscore}{\kern0pt}def%
\isanewline%
}%
\SNIP{SIGA-Paper-Statements:thm:tc0-cS-def-1}{%
\isa{\isaconst{tc{\isadigit{0}}{\isacharunderscore}{\kern0pt}cS}\ {\isasymequiv}\ \isactrlbold n{\isasymlbrace}\isaconst{tc{\isadigit{0}}{\isacharunderscore}{\kern0pt}Set}\ \isactrlbold v\isactrlsub {\isadigit{0}}{\isasymrbrace}}%
}%
\SNIP{SIGA-Paper-Statements:thm:lvgAnte-def-0}{%
\isakeywordONE{thm}\isamarkupfalse%
\ lvgAnte{\isacharunderscore}{\kern0pt}def%
\isanewline%
}%
\SNIP{SIGA-Paper-Statements:thm:lvgAnte-def-1}{%
\isa{\isaconst{lvgAnte}\ \isavar{Rv}\ \isavar{KU}\ \isavar{KH}\ \isavar{k}\ \isavar{ts}\ {\isasymequiv}\ if\ \isavar{k}\ {\isacharequal}{\kern0pt}\ {\isadigit{1}}{\isadigit{0}}\ then\ \isaconst{sri{\isacharunderscore}{\kern0pt}acc}\ \isavar{Rv}\ \isactrlbold {\isasymcdot}\ \isaconst{hd}\ \isavar{ts}\ \isactrlbold {\isasymand}\ \isaconst{lvgTO}\ \isavar{Rv}\ \isavar{KU}\ \isavar{KH}\ {\isacharparenleft}{\kern0pt}\isaconst{hd}\ \isavar{ts}{\isacharparenright}{\kern0pt}\ \isactrlbold {\isasymcdot}\ {\isacharparenleft}{\kern0pt}\isavar{ts}\ {\isacharbang}{\kern0pt}\ {\isadigit{1}}{\isacharparenright}{\kern0pt}\ else\ if\ \isavar{k}\ {\isacharequal}{\kern0pt}\ {\isadigit{1}}{\isadigit{1}}\ then\ \isaconst{lvnHL}\ {\isacharparenleft}{\kern0pt}\isaconst{lvgTO}\ \isavar{Rv}\ \isavar{KU}\ \isavar{KH}\ {\isacharparenleft}{\kern0pt}\isaconst{hd}\ \isavar{ts}{\isacharparenright}{\kern0pt}{\isacharparenright}{\kern0pt}\ {\isacharparenleft}{\kern0pt}\isavar{ts}\ {\isacharbang}{\kern0pt}\ {\isadigit{1}}{\isacharparenright}{\kern0pt}\ {\isacharparenleft}{\kern0pt}\isavar{ts}\ {\isacharbang}{\kern0pt}\ {\isadigit{2}}{\isacharparenright}{\kern0pt}\ else\ \isactrlbold {\isadigit{0}}\ \isactrlbold {\isacharequal}{\kern0pt}\ \isactrlbold S\ \isactrlbold {\isadigit{0}}}%
}%
\SNIP{SIGA-Paper-Statements:context:c3x-trc+3-0}{%
\isakeywordONE{context}\isamarkupfalse%
\ c{\isadigit{3}}x{\isacharunderscore}{\kern0pt}trc%
}%
\SNIP{SIGA-Paper-Statements:thm:tc0-tin-cxc-0}{%
\isakeywordONE{thm}\isamarkupfalse%
\ tc{\isadigit{0}}{\isacharunderscore}{\kern0pt}tin{\isacharunderscore}{\kern0pt}cxc%
\isanewline%
}%
\SNIP{SIGA-Paper-Statements:thm:tc0-tin-cxc-1}{%
\isa{{\isasymlbrakk}{\isadigit{1}}{\isadigit{0}}\ {\isasymin}\ \isafree{E}{\isacharsemicolon}{\kern0pt}\ \isaconst{wfcW}\ {\isacharparenleft}{\kern0pt}\isaconst{wftx}\ \isafree{E}{\isacharparenright}{\kern0pt}\ \isavar{{\isasymGamma}}{\isacharsemicolon}{\kern0pt}\ \isaconst{c{\isadigit{3}}x{\isacharunderscore}{\kern0pt}Nw}\ \isavar{{\isasymGamma}}\ \isavar{x}{\isacharsemicolon}{\kern0pt}\ \isaconst{c{\isadigit{3}}x{\isacharunderscore}{\kern0pt}Nw}\ \isavar{{\isasymGamma}}\ \isavar{c}{\isacharsemicolon}{\kern0pt}\ {\isasymAnd}\isabound{{\isasymTheta}}\ \isabound{w}\ \isabound{y}{\isachardot}{\kern0pt}\ {\isasymlbrakk}{\isasymAnd}\isabound{{\isasympsi}}{\isachardot}{\kern0pt}\ \isavar{{\isasymGamma}}\ {\isasymturnstile}\ \isabound{{\isasympsi}}\ {\isasymLongrightarrow}\ \isabound{{\isasymTheta}}\ {\isasymturnstile}\ \isabound{{\isasympsi}}{\isacharsemicolon}{\kern0pt}\ \isaconst{wfcW}\ {\isacharparenleft}{\kern0pt}\isaconst{wftx}\ \isafree{E}{\isacharparenright}{\kern0pt}\ \isabound{{\isasymTheta}}{\isacharsemicolon}{\kern0pt}\ \isaconst{c{\isadigit{3}}x{\isacharunderscore}{\kern0pt}Nw}\ \isabound{{\isasymTheta}}\ \isabound{w}{\isacharsemicolon}{\kern0pt}\ \isaconst{c{\isadigit{3}}x{\isacharunderscore}{\kern0pt}Nw}\ \isabound{{\isasymTheta}}\ \isabound{y}{\isacharsemicolon}{\kern0pt}\ \isabound{{\isasymTheta}}\ {\isasymturnstile}\ \isabound{w}\ \isactrlbold {\isacharequal}{\kern0pt}\ \isaconst{tc{\isadigit{0}}{\isacharunderscore}{\kern0pt}W}\ \isavar{c}\ \isabound{y}{\isasymrbrakk}\ {\isasymLongrightarrow}\ \isabound{{\isasymTheta}}\ {\isasymturnstile}\ \isaconst{tV}\ \isaconst{Tt}\ {\isacharparenleft}{\kern0pt}\isaconst{lvpRcO}\ {\isacharparenleft}{\kern0pt}\isactrlbold n{\isasymlbrace}\isaconst{trmGfix}\ \isaconst{tc{\isadigit{0}}{\isacharunderscore}{\kern0pt}Phi{\isadigit{0}}}{\isasymrbrace}{\isacharparenright}{\kern0pt}\ \isavar{x}\ \isabound{w}\ \isabound{y}{\isacharparenright}{\kern0pt}\ {\isacharparenleft}{\kern0pt}\isactrlbold n\isaconst{Suc}\ {\isadigit{0}}{\isacharparenright}{\kern0pt}{\isasymrbrakk}\ {\isasymLongrightarrow}\ \isavar{{\isasymGamma}}\ {\isasymturnstile}\ \isaconst{Tt}\ \isactrlbold {\isasymcdot}\ \isaconst{trP}\ \isactrlbold {\isadigit{0}}\ {\isacharparenleft}{\kern0pt}\isaconst{mkAppS}\ {\isacharparenleft}{\kern0pt}\isactrlbold n{\isasymlbrace}\isaconst{trmGfix}\ \isaconst{tc{\isadigit{0}}{\isacharunderscore}{\kern0pt}Phi{\isadigit{0}}}{\isasymrbrace}{\isacharparenright}{\kern0pt}\ {\isacharparenleft}{\kern0pt}\isaconst{trNumC}\ {\isacharparenleft}{\kern0pt}\isaconst{tc{\isadigit{0}}{\isacharunderscore}{\kern0pt}tc}\ \isavar{x}\ \isavar{c}{\isacharparenright}{\kern0pt}{\isacharparenright}{\kern0pt}{\isacharparenright}{\kern0pt}\ {\isacharparenleft}{\kern0pt}\isactrlbold n\isaconst{Suc}\ {\isadigit{0}}{\isacharparenright}{\kern0pt}}%
}%
\SNIP{SIGA-Paper-Statements:context:lvg+4-0}{%
\isakeywordONE{context}\isamarkupfalse%
\ lvg%
}%
\SNIP{SIGA-Paper-Statements:thm:tcm-mem-0}{%
\isakeywordONE{thm}\isamarkupfalse%
\ tcm{\isacharunderscore}{\kern0pt}mem%
\isanewline%
}%
\SNIP{SIGA-Paper-Statements:thm:tcm-mem-1}{%
\isa{{\isasymlbrakk}\isaconst{lvgAccLaw}\ \isafree{Rv}{\isacharsemicolon}{\kern0pt}\ \isaconst{wfcW}\ {\isacharparenleft}{\kern0pt}\isaconst{wftx}\ {\isacharbraceleft}{\kern0pt}{\isadigit{1}}{\isadigit{0}}{\isacharcomma}{\kern0pt}\ {\isadigit{1}}{\isadigit{1}}{\isacharbraceright}{\kern0pt}{\isacharparenright}{\kern0pt}\ \isavar{{\isasymGamma}}{\isacharsemicolon}{\kern0pt}\ \isaconst{wft}\ \isavar{u}{\isacharsemicolon}{\kern0pt}\ \isaconst{prf{\isacharunderscore}{\kern0pt}derives{\isachardot}{\kern0pt}entails}\ {\isacharparenleft}{\kern0pt}\isaconst{sri{\isacharunderscore}{\kern0pt}host{\isachardot}{\kern0pt}sri{\isacharunderscore}{\kern0pt}derives}\ {\isacharbraceleft}{\kern0pt}{\isadigit{1}}{\isadigit{0}}{\isacharcomma}{\kern0pt}\ {\isadigit{1}}{\isadigit{1}}{\isacharbraceright}{\kern0pt}\ \isaconst{lvnAr}\ {\isacharparenleft}{\kern0pt}\isaconst{lvgAnte}\ \isafree{Rv}\ {\isacharparenleft}{\kern0pt}\isaconst{lvgKU}\ \isafree{Rv}{\isacharparenright}{\kern0pt}\ {\isacharparenleft}{\kern0pt}\isaconst{lvgKH}\ \isafree{Rv}{\isacharparenright}{\kern0pt}{\isacharparenright}{\kern0pt}\ {\isacharparenleft}{\kern0pt}\isaconst{sri{\isacharunderscore}{\kern0pt}tab{\isachardot}{\kern0pt}sgf{\isacharunderscore}{\kern0pt}gfix}\ {\isacharbraceleft}{\kern0pt}{\isadigit{1}}{\isadigit{0}}{\isacharcomma}{\kern0pt}\ {\isadigit{1}}{\isadigit{1}}{\isacharbraceright}{\kern0pt}\ \isaconst{lvnAr}{\isacharparenright}{\kern0pt}\ {\isacharparenleft}{\kern0pt}{\isasymlambda}{\isacharunderscore}{\kern0pt}\ {\isacharunderscore}{\kern0pt}{\isachardot}{\kern0pt}\ {\isacharbrackleft}{\kern0pt}{\isacharbrackright}{\kern0pt}{\isacharparenright}{\kern0pt}{\isacharparenright}{\kern0pt}\ \isavar{{\isasymGamma}}\ {\isacharparenleft}{\kern0pt}\isavar{u}\ \isactrlbold N{\isacharparenright}{\kern0pt}{\isacharsemicolon}{\kern0pt}\ \isaconst{prf{\isacharunderscore}{\kern0pt}derives{\isachardot}{\kern0pt}entails}\ {\isacharparenleft}{\kern0pt}\isaconst{sri{\isacharunderscore}{\kern0pt}host{\isachardot}{\kern0pt}sri{\isacharunderscore}{\kern0pt}derives}\ {\isacharbraceleft}{\kern0pt}{\isadigit{1}}{\isadigit{0}}{\isacharcomma}{\kern0pt}\ {\isadigit{1}}{\isadigit{1}}{\isacharbraceright}{\kern0pt}\ \isaconst{lvnAr}\ {\isacharparenleft}{\kern0pt}\isaconst{lvgAnte}\ \isafree{Rv}\ {\isacharparenleft}{\kern0pt}\isaconst{lvgKU}\ \isafree{Rv}{\isacharparenright}{\kern0pt}\ {\isacharparenleft}{\kern0pt}\isaconst{lvgKH}\ \isafree{Rv}{\isacharparenright}{\kern0pt}{\isacharparenright}{\kern0pt}\ {\isacharparenleft}{\kern0pt}\isaconst{sri{\isacharunderscore}{\kern0pt}tab{\isachardot}{\kern0pt}sgf{\isacharunderscore}{\kern0pt}gfix}\ {\isacharbraceleft}{\kern0pt}{\isadigit{1}}{\isadigit{0}}{\isacharcomma}{\kern0pt}\ {\isadigit{1}}{\isadigit{1}}{\isacharbraceright}{\kern0pt}\ \isaconst{lvnAr}{\isacharparenright}{\kern0pt}\ {\isacharparenleft}{\kern0pt}{\isasymlambda}{\isacharunderscore}{\kern0pt}\ {\isacharunderscore}{\kern0pt}{\isachardot}{\kern0pt}\ {\isacharbrackleft}{\kern0pt}{\isacharbrackright}{\kern0pt}{\isacharparenright}{\kern0pt}{\isacharparenright}{\kern0pt}\ \isavar{{\isasymGamma}}\ {\isacharparenleft}{\kern0pt}\isafree{Rv}\ \isactrlbold {\isasymcdot}\ \isavar{u}\ \isactrlbold {\isasymcdot}\ {\isacharparenleft}{\kern0pt}\isactrlbold n\isavar{b}{\isacharparenright}{\kern0pt}{\isacharparenright}{\kern0pt}{\isasymrbrakk}\ {\isasymLongrightarrow}\ \isaconst{prf{\isacharunderscore}{\kern0pt}derives{\isachardot}{\kern0pt}entails}\ {\isacharparenleft}{\kern0pt}\isaconst{sri{\isacharunderscore}{\kern0pt}host{\isachardot}{\kern0pt}sri{\isacharunderscore}{\kern0pt}derives}\ {\isacharbraceleft}{\kern0pt}{\isadigit{1}}{\isadigit{0}}{\isacharcomma}{\kern0pt}\ {\isadigit{1}}{\isadigit{1}}{\isacharbraceright}{\kern0pt}\ \isaconst{lvnAr}\ {\isacharparenleft}{\kern0pt}\isaconst{lvgAnte}\ \isafree{Rv}\ {\isacharparenleft}{\kern0pt}\isaconst{lvgKU}\ \isafree{Rv}{\isacharparenright}{\kern0pt}\ {\isacharparenleft}{\kern0pt}\isaconst{lvgKH}\ \isafree{Rv}{\isacharparenright}{\kern0pt}{\isacharparenright}{\kern0pt}\ {\isacharparenleft}{\kern0pt}\isaconst{sri{\isacharunderscore}{\kern0pt}tab{\isachardot}{\kern0pt}sgf{\isacharunderscore}{\kern0pt}gfix}\ {\isacharbraceleft}{\kern0pt}{\isadigit{1}}{\isadigit{0}}{\isacharcomma}{\kern0pt}\ {\isadigit{1}}{\isadigit{1}}{\isacharbraceright}{\kern0pt}\ \isaconst{lvnAr}{\isacharparenright}{\kern0pt}\ {\isacharparenleft}{\kern0pt}{\isasymlambda}{\isacharunderscore}{\kern0pt}\ {\isacharunderscore}{\kern0pt}{\isachardot}{\kern0pt}\ {\isacharbrackleft}{\kern0pt}{\isacharbrackright}{\kern0pt}{\isacharparenright}{\kern0pt}{\isacharparenright}{\kern0pt}\ \isavar{{\isasymGamma}}\ {\isacharparenleft}{\kern0pt}\isaconst{lvgAnte}\ \isafree{Rv}\ {\isacharparenleft}{\kern0pt}\isaconst{lvgKU}\ \isafree{Rv}{\isacharparenright}{\kern0pt}\ {\isacharparenleft}{\kern0pt}\isaconst{lvgKH}\ \isafree{Rv}{\isacharparenright}{\kern0pt}\ {\isadigit{1}}{\isadigit{0}}\ {\isacharbrackleft}{\kern0pt}\isactrlbold n\isavar{b}{\isacharcomma}{\kern0pt}\ \isaconst{tc{\isadigit{0}}{\isacharunderscore}{\kern0pt}W}\ \isaconst{tc{\isadigit{0}}{\isacharunderscore}{\kern0pt}cS}\ {\isacharparenleft}{\kern0pt}\isaconst{tc{\isadigit{0}}{\isacharunderscore}{\kern0pt}tc}\ \isavar{u}\ \isaconst{tc{\isadigit{0}}{\isacharunderscore}{\kern0pt}cS}{\isacharparenright}{\kern0pt}{\isacharbrackright}{\kern0pt}{\isacharparenright}{\kern0pt}}%
}%
\SNIP{SIGA-Paper-Statements:context:rga+71-0}{%
\isakeywordONE{context}\isamarkupfalse%
\ rga%
}%
\SNIP{SIGA-Paper-Statements:thm:tcm-mem-num-0}{%
\isakeywordONE{thm}\isamarkupfalse%
\ tcm{\isacharunderscore}{\kern0pt}mem{\isacharunderscore}{\kern0pt}num%
\isanewline%
}%
\SNIP{SIGA-Paper-Statements:thm:tcm-mem-num-1}{%
\isa{{\isasymlbrakk}\isaconst{wfcW}\ {\isacharparenleft}{\kern0pt}\isaconst{wftx}\ {\isacharbraceleft}{\kern0pt}{\isadigit{1}}{\isadigit{0}}{\isacharcomma}{\kern0pt}\ {\isadigit{1}}{\isadigit{1}}{\isacharbraceright}{\kern0pt}{\isacharparenright}{\kern0pt}\ \isavar{{\isasymGamma}}{\isacharsemicolon}{\kern0pt}\ \isaconst{wft}\ \isavar{u}{\isacharsemicolon}{\kern0pt}\ \isaconst{prf{\isacharunderscore}{\kern0pt}derives{\isachardot}{\kern0pt}entails}\ {\isacharparenleft}{\kern0pt}\isaconst{sri{\isacharunderscore}{\kern0pt}host{\isachardot}{\kern0pt}sri{\isacharunderscore}{\kern0pt}derives}\ {\isacharbraceleft}{\kern0pt}{\isadigit{1}}{\isadigit{0}}{\isacharcomma}{\kern0pt}\ {\isadigit{1}}{\isadigit{1}}{\isacharbraceright}{\kern0pt}\ \isaconst{lvnAr}\ {\isacharparenleft}{\kern0pt}\isaconst{lvnAnte}\ \isaconst{lvnKU}\ \isaconst{lvnKH}{\isacharparenright}{\kern0pt}\ {\isacharparenleft}{\kern0pt}\isaconst{sri{\isacharunderscore}{\kern0pt}tab{\isachardot}{\kern0pt}sgf{\isacharunderscore}{\kern0pt}gfix}\ {\isacharbraceleft}{\kern0pt}{\isadigit{1}}{\isadigit{0}}{\isacharcomma}{\kern0pt}\ {\isadigit{1}}{\isadigit{1}}{\isacharbraceright}{\kern0pt}\ \isaconst{lvnAr}{\isacharparenright}{\kern0pt}\ {\isacharparenleft}{\kern0pt}{\isasymlambda}{\isacharunderscore}{\kern0pt}\ {\isacharunderscore}{\kern0pt}{\isachardot}{\kern0pt}\ {\isacharbrackleft}{\kern0pt}{\isacharbrackright}{\kern0pt}{\isacharparenright}{\kern0pt}{\isacharparenright}{\kern0pt}\ \isavar{{\isasymGamma}}\ {\isacharparenleft}{\kern0pt}\isavar{u}\ \isactrlbold N{\isacharparenright}{\kern0pt}{\isacharsemicolon}{\kern0pt}\ \isaconst{prf{\isacharunderscore}{\kern0pt}derives{\isachardot}{\kern0pt}entails}\ {\isacharparenleft}{\kern0pt}\isaconst{sri{\isacharunderscore}{\kern0pt}host{\isachardot}{\kern0pt}sri{\isacharunderscore}{\kern0pt}derives}\ {\isacharbraceleft}{\kern0pt}{\isadigit{1}}{\isadigit{0}}{\isacharcomma}{\kern0pt}\ {\isadigit{1}}{\isadigit{1}}{\isacharbraceright}{\kern0pt}\ \isaconst{lvnAr}\ {\isacharparenleft}{\kern0pt}\isaconst{lvnAnte}\ \isaconst{lvnKU}\ \isaconst{lvnKH}{\isacharparenright}{\kern0pt}\ {\isacharparenleft}{\kern0pt}\isaconst{sri{\isacharunderscore}{\kern0pt}tab{\isachardot}{\kern0pt}sgf{\isacharunderscore}{\kern0pt}gfix}\ {\isacharbraceleft}{\kern0pt}{\isadigit{1}}{\isadigit{0}}{\isacharcomma}{\kern0pt}\ {\isadigit{1}}{\isadigit{1}}{\isacharbraceright}{\kern0pt}\ \isaconst{lvnAr}{\isacharparenright}{\kern0pt}\ {\isacharparenleft}{\kern0pt}{\isasymlambda}{\isacharunderscore}{\kern0pt}\ {\isacharunderscore}{\kern0pt}{\isachardot}{\kern0pt}\ {\isacharbrackleft}{\kern0pt}{\isacharbrackright}{\kern0pt}{\isacharparenright}{\kern0pt}{\isacharparenright}{\kern0pt}\ \isavar{{\isasymGamma}}\ {\isacharparenleft}{\kern0pt}\isaconst{sri{\isacharunderscore}{\kern0pt}ltR}\ \isactrlbold {\isasymcdot}\ \isavar{u}\ \isactrlbold {\isasymcdot}\ {\isacharparenleft}{\kern0pt}\isactrlbold n\isavar{b}{\isacharparenright}{\kern0pt}{\isacharparenright}{\kern0pt}{\isasymrbrakk}\ {\isasymLongrightarrow}\ \isaconst{prf{\isacharunderscore}{\kern0pt}derives{\isachardot}{\kern0pt}entails}\ {\isacharparenleft}{\kern0pt}\isaconst{sri{\isacharunderscore}{\kern0pt}host{\isachardot}{\kern0pt}sri{\isacharunderscore}{\kern0pt}derives}\ {\isacharbraceleft}{\kern0pt}{\isadigit{1}}{\isadigit{0}}{\isacharcomma}{\kern0pt}\ {\isadigit{1}}{\isadigit{1}}{\isacharbraceright}{\kern0pt}\ \isaconst{lvnAr}\ {\isacharparenleft}{\kern0pt}\isaconst{lvnAnte}\ \isaconst{lvnKU}\ \isaconst{lvnKH}{\isacharparenright}{\kern0pt}\ {\isacharparenleft}{\kern0pt}\isaconst{sri{\isacharunderscore}{\kern0pt}tab{\isachardot}{\kern0pt}sgf{\isacharunderscore}{\kern0pt}gfix}\ {\isacharbraceleft}{\kern0pt}{\isadigit{1}}{\isadigit{0}}{\isacharcomma}{\kern0pt}\ {\isadigit{1}}{\isadigit{1}}{\isacharbraceright}{\kern0pt}\ \isaconst{lvnAr}{\isacharparenright}{\kern0pt}\ {\isacharparenleft}{\kern0pt}{\isasymlambda}{\isacharunderscore}{\kern0pt}\ {\isacharunderscore}{\kern0pt}{\isachardot}{\kern0pt}\ {\isacharbrackleft}{\kern0pt}{\isacharbrackright}{\kern0pt}{\isacharparenright}{\kern0pt}{\isacharparenright}{\kern0pt}\ \isavar{{\isasymGamma}}\ {\isacharparenleft}{\kern0pt}\isaconst{lvnAnte}\ \isaconst{lvnKU}\ \isaconst{lvnKH}\ {\isadigit{1}}{\isadigit{0}}\ {\isacharbrackleft}{\kern0pt}\isactrlbold n\isavar{b}{\isacharcomma}{\kern0pt}\ \isaconst{tc{\isadigit{0}}{\isacharunderscore}{\kern0pt}W}\ \isaconst{tc{\isadigit{0}}{\isacharunderscore}{\kern0pt}cS}\ {\isacharparenleft}{\kern0pt}\isaconst{tc{\isadigit{0}}{\isacharunderscore}{\kern0pt}tc}\ \isavar{u}\ \isaconst{tc{\isadigit{0}}{\isacharunderscore}{\kern0pt}cS}{\isacharparenright}{\kern0pt}{\isacharbrackright}{\kern0pt}{\isacharparenright}{\kern0pt}}%
}%
\SNIP{SIGA-Paper-Statements:thm:tcm-mem-cnf-0}{%
\isakeywordONE{thm}\isamarkupfalse%
\ tcm{\isacharunderscore}{\kern0pt}mem{\isacharunderscore}{\kern0pt}cnf%
\isanewline%
}%
\SNIP{SIGA-Paper-Statements:thm:tcm-mem-cnf-1}{%
\isa{{\isasymlbrakk}\isaconst{wfcW}\ {\isacharparenleft}{\kern0pt}\isaconst{wftx}\ {\isacharbraceleft}{\kern0pt}{\isadigit{1}}{\isadigit{0}}{\isacharcomma}{\kern0pt}\ {\isadigit{1}}{\isadigit{1}}{\isacharbraceright}{\kern0pt}{\isacharparenright}{\kern0pt}\ \isavar{{\isasymGamma}}{\isacharsemicolon}{\kern0pt}\ \isaconst{wft}\ \isavar{u}{\isacharsemicolon}{\kern0pt}\ \isaconst{prf{\isacharunderscore}{\kern0pt}derives{\isachardot}{\kern0pt}entails}\ {\isacharparenleft}{\kern0pt}\isaconst{sri{\isacharunderscore}{\kern0pt}host{\isachardot}{\kern0pt}sri{\isacharunderscore}{\kern0pt}derives}\ {\isacharbraceleft}{\kern0pt}{\isadigit{1}}{\isadigit{0}}{\isacharcomma}{\kern0pt}\ {\isadigit{1}}{\isadigit{1}}{\isacharbraceright}{\kern0pt}\ \isaconst{lvnAr}\ {\isacharparenleft}{\kern0pt}\isaconst{lvgAnte}\ \isaconst{sri{\isacharunderscore}{\kern0pt}cnfR}\ {\isacharparenleft}{\kern0pt}\isaconst{lvgKU}\ \isaconst{sri{\isacharunderscore}{\kern0pt}cnfR}{\isacharparenright}{\kern0pt}\ {\isacharparenleft}{\kern0pt}\isaconst{lvgKH}\ \isaconst{sri{\isacharunderscore}{\kern0pt}cnfR}{\isacharparenright}{\kern0pt}{\isacharparenright}{\kern0pt}\ {\isacharparenleft}{\kern0pt}\isaconst{sri{\isacharunderscore}{\kern0pt}tab{\isachardot}{\kern0pt}sgf{\isacharunderscore}{\kern0pt}gfix}\ {\isacharbraceleft}{\kern0pt}{\isadigit{1}}{\isadigit{0}}{\isacharcomma}{\kern0pt}\ {\isadigit{1}}{\isadigit{1}}{\isacharbraceright}{\kern0pt}\ \isaconst{lvnAr}{\isacharparenright}{\kern0pt}\ {\isacharparenleft}{\kern0pt}{\isasymlambda}{\isacharunderscore}{\kern0pt}\ {\isacharunderscore}{\kern0pt}{\isachardot}{\kern0pt}\ {\isacharbrackleft}{\kern0pt}{\isacharbrackright}{\kern0pt}{\isacharparenright}{\kern0pt}{\isacharparenright}{\kern0pt}\ \isavar{{\isasymGamma}}\ {\isacharparenleft}{\kern0pt}\isavar{u}\ \isactrlbold N{\isacharparenright}{\kern0pt}{\isacharsemicolon}{\kern0pt}\ \isaconst{prf{\isacharunderscore}{\kern0pt}derives{\isachardot}{\kern0pt}entails}\ {\isacharparenleft}{\kern0pt}\isaconst{sri{\isacharunderscore}{\kern0pt}host{\isachardot}{\kern0pt}sri{\isacharunderscore}{\kern0pt}derives}\ {\isacharbraceleft}{\kern0pt}{\isadigit{1}}{\isadigit{0}}{\isacharcomma}{\kern0pt}\ {\isadigit{1}}{\isadigit{1}}{\isacharbraceright}{\kern0pt}\ \isaconst{lvnAr}\ {\isacharparenleft}{\kern0pt}\isaconst{lvgAnte}\ \isaconst{sri{\isacharunderscore}{\kern0pt}cnfR}\ {\isacharparenleft}{\kern0pt}\isaconst{lvgKU}\ \isaconst{sri{\isacharunderscore}{\kern0pt}cnfR}{\isacharparenright}{\kern0pt}\ {\isacharparenleft}{\kern0pt}\isaconst{lvgKH}\ \isaconst{sri{\isacharunderscore}{\kern0pt}cnfR}{\isacharparenright}{\kern0pt}{\isacharparenright}{\kern0pt}\ {\isacharparenleft}{\kern0pt}\isaconst{sri{\isacharunderscore}{\kern0pt}tab{\isachardot}{\kern0pt}sgf{\isacharunderscore}{\kern0pt}gfix}\ {\isacharbraceleft}{\kern0pt}{\isadigit{1}}{\isadigit{0}}{\isacharcomma}{\kern0pt}\ {\isadigit{1}}{\isadigit{1}}{\isacharbraceright}{\kern0pt}\ \isaconst{lvnAr}{\isacharparenright}{\kern0pt}\ {\isacharparenleft}{\kern0pt}{\isasymlambda}{\isacharunderscore}{\kern0pt}\ {\isacharunderscore}{\kern0pt}{\isachardot}{\kern0pt}\ {\isacharbrackleft}{\kern0pt}{\isacharbrackright}{\kern0pt}{\isacharparenright}{\kern0pt}{\isacharparenright}{\kern0pt}\ \isavar{{\isasymGamma}}\ {\isacharparenleft}{\kern0pt}\isaconst{sri{\isacharunderscore}{\kern0pt}cnfR}\ \isactrlbold {\isasymcdot}\ \isavar{u}\ \isactrlbold {\isasymcdot}\ {\isacharparenleft}{\kern0pt}\isactrlbold n\isavar{b}{\isacharparenright}{\kern0pt}{\isacharparenright}{\kern0pt}{\isasymrbrakk}\ {\isasymLongrightarrow}\ \isaconst{prf{\isacharunderscore}{\kern0pt}derives{\isachardot}{\kern0pt}entails}\ {\isacharparenleft}{\kern0pt}\isaconst{sri{\isacharunderscore}{\kern0pt}host{\isachardot}{\kern0pt}sri{\isacharunderscore}{\kern0pt}derives}\ {\isacharbraceleft}{\kern0pt}{\isadigit{1}}{\isadigit{0}}{\isacharcomma}{\kern0pt}\ {\isadigit{1}}{\isadigit{1}}{\isacharbraceright}{\kern0pt}\ \isaconst{lvnAr}\ {\isacharparenleft}{\kern0pt}\isaconst{lvgAnte}\ \isaconst{sri{\isacharunderscore}{\kern0pt}cnfR}\ {\isacharparenleft}{\kern0pt}\isaconst{lvgKU}\ \isaconst{sri{\isacharunderscore}{\kern0pt}cnfR}{\isacharparenright}{\kern0pt}\ {\isacharparenleft}{\kern0pt}\isaconst{lvgKH}\ \isaconst{sri{\isacharunderscore}{\kern0pt}cnfR}{\isacharparenright}{\kern0pt}{\isacharparenright}{\kern0pt}\ {\isacharparenleft}{\kern0pt}\isaconst{sri{\isacharunderscore}{\kern0pt}tab{\isachardot}{\kern0pt}sgf{\isacharunderscore}{\kern0pt}gfix}\ {\isacharbraceleft}{\kern0pt}{\isadigit{1}}{\isadigit{0}}{\isacharcomma}{\kern0pt}\ {\isadigit{1}}{\isadigit{1}}{\isacharbraceright}{\kern0pt}\ \isaconst{lvnAr}{\isacharparenright}{\kern0pt}\ {\isacharparenleft}{\kern0pt}{\isasymlambda}{\isacharunderscore}{\kern0pt}\ {\isacharunderscore}{\kern0pt}{\isachardot}{\kern0pt}\ {\isacharbrackleft}{\kern0pt}{\isacharbrackright}{\kern0pt}{\isacharparenright}{\kern0pt}{\isacharparenright}{\kern0pt}\ \isavar{{\isasymGamma}}\ {\isacharparenleft}{\kern0pt}\isaconst{lvgAnte}\ \isaconst{sri{\isacharunderscore}{\kern0pt}cnfR}\ {\isacharparenleft}{\kern0pt}\isaconst{lvgKU}\ \isaconst{sri{\isacharunderscore}{\kern0pt}cnfR}{\isacharparenright}{\kern0pt}\ {\isacharparenleft}{\kern0pt}\isaconst{lvgKH}\ \isaconst{sri{\isacharunderscore}{\kern0pt}cnfR}{\isacharparenright}{\kern0pt}\ {\isadigit{1}}{\isadigit{0}}\ {\isacharbrackleft}{\kern0pt}\isactrlbold n\isavar{b}{\isacharcomma}{\kern0pt}\ \isaconst{tc{\isadigit{0}}{\isacharunderscore}{\kern0pt}W}\ \isaconst{tc{\isadigit{0}}{\isacharunderscore}{\kern0pt}cS}\ {\isacharparenleft}{\kern0pt}\isaconst{tc{\isadigit{0}}{\isacharunderscore}{\kern0pt}tc}\ \isavar{u}\ \isaconst{tc{\isadigit{0}}{\isacharunderscore}{\kern0pt}cS}{\isacharparenright}{\kern0pt}{\isacharbrackright}{\kern0pt}{\isacharparenright}{\kern0pt}}%
}%
\SNIP{SIGA-Paper-Statements:thm:tcm-mem-om-0}{%
\isakeywordONE{thm}\isamarkupfalse%
\ tcm{\isacharunderscore}{\kern0pt}mem{\isacharunderscore}{\kern0pt}om%
\isanewline%
}%
\SNIP{SIGA-Paper-Statements:thm:tcm-mem-om-1}{%
\isa{{\isasymlbrakk}\isaconst{wfcW}\ {\isacharparenleft}{\kern0pt}\isaconst{wftx}\ {\isacharbraceleft}{\kern0pt}{\isadigit{1}}{\isadigit{0}}{\isacharcomma}{\kern0pt}\ {\isadigit{1}}{\isadigit{1}}{\isacharbraceright}{\kern0pt}{\isacharparenright}{\kern0pt}\ \isavar{{\isasymGamma}}{\isacharsemicolon}{\kern0pt}\ \isaconst{wft}\ \isavar{u}{\isacharsemicolon}{\kern0pt}\ \isaconst{prf{\isacharunderscore}{\kern0pt}derives{\isachardot}{\kern0pt}entails}\ {\isacharparenleft}{\kern0pt}\isaconst{sri{\isacharunderscore}{\kern0pt}host{\isachardot}{\kern0pt}sri{\isacharunderscore}{\kern0pt}derives}\ {\isacharbraceleft}{\kern0pt}{\isadigit{1}}{\isadigit{0}}{\isacharcomma}{\kern0pt}\ {\isadigit{1}}{\isadigit{1}}{\isacharbraceright}{\kern0pt}\ \isaconst{lvnAr}\ {\isacharparenleft}{\kern0pt}\isaconst{lvgAnte}\ \isaconst{sri{\isacharunderscore}{\kern0pt}cnfR}\ {\isacharparenleft}{\kern0pt}\isaconst{lvgKU}\ \isaconst{sri{\isacharunderscore}{\kern0pt}cnfR}{\isacharparenright}{\kern0pt}\ {\isacharparenleft}{\kern0pt}\isaconst{lvgKH}\ \isaconst{sri{\isacharunderscore}{\kern0pt}cnfR}{\isacharparenright}{\kern0pt}{\isacharparenright}{\kern0pt}\ {\isacharparenleft}{\kern0pt}\isaconst{sri{\isacharunderscore}{\kern0pt}tab{\isachardot}{\kern0pt}sgf{\isacharunderscore}{\kern0pt}gfix}\ {\isacharbraceleft}{\kern0pt}{\isadigit{1}}{\isadigit{0}}{\isacharcomma}{\kern0pt}\ {\isadigit{1}}{\isadigit{1}}{\isacharbraceright}{\kern0pt}\ \isaconst{lvnAr}{\isacharparenright}{\kern0pt}\ {\isacharparenleft}{\kern0pt}{\isasymlambda}{\isacharunderscore}{\kern0pt}\ {\isacharunderscore}{\kern0pt}{\isachardot}{\kern0pt}\ {\isacharbrackleft}{\kern0pt}{\isacharbrackright}{\kern0pt}{\isacharparenright}{\kern0pt}{\isacharparenright}{\kern0pt}\ \isavar{{\isasymGamma}}\ {\isacharparenleft}{\kern0pt}\isavar{u}\ \isactrlbold N{\isacharparenright}{\kern0pt}{\isacharsemicolon}{\kern0pt}\ \isaconst{prf{\isacharunderscore}{\kern0pt}derives{\isachardot}{\kern0pt}entails}\ {\isacharparenleft}{\kern0pt}\isaconst{sri{\isacharunderscore}{\kern0pt}host{\isachardot}{\kern0pt}sri{\isacharunderscore}{\kern0pt}derives}\ {\isacharbraceleft}{\kern0pt}{\isadigit{1}}{\isadigit{0}}{\isacharcomma}{\kern0pt}\ {\isadigit{1}}{\isadigit{1}}{\isacharbraceright}{\kern0pt}\ \isaconst{lvnAr}\ {\isacharparenleft}{\kern0pt}\isaconst{lvgAnte}\ \isaconst{sri{\isacharunderscore}{\kern0pt}cnfR}\ {\isacharparenleft}{\kern0pt}\isaconst{lvgKU}\ \isaconst{sri{\isacharunderscore}{\kern0pt}cnfR}{\isacharparenright}{\kern0pt}\ {\isacharparenleft}{\kern0pt}\isaconst{lvgKH}\ \isaconst{sri{\isacharunderscore}{\kern0pt}cnfR}{\isacharparenright}{\kern0pt}{\isacharparenright}{\kern0pt}\ {\isacharparenleft}{\kern0pt}\isaconst{sri{\isacharunderscore}{\kern0pt}tab{\isachardot}{\kern0pt}sgf{\isacharunderscore}{\kern0pt}gfix}\ {\isacharbraceleft}{\kern0pt}{\isadigit{1}}{\isadigit{0}}{\isacharcomma}{\kern0pt}\ {\isadigit{1}}{\isadigit{1}}{\isacharbraceright}{\kern0pt}\ \isaconst{lvnAr}{\isacharparenright}{\kern0pt}\ {\isacharparenleft}{\kern0pt}{\isasymlambda}{\isacharunderscore}{\kern0pt}\ {\isacharunderscore}{\kern0pt}{\isachardot}{\kern0pt}\ {\isacharbrackleft}{\kern0pt}{\isacharbrackright}{\kern0pt}{\isacharparenright}{\kern0pt}{\isacharparenright}{\kern0pt}\ \isavar{{\isasymGamma}}\ {\isacharparenleft}{\kern0pt}\isaconst{sri{\isacharunderscore}{\kern0pt}cnfR}\ \isactrlbold {\isasymcdot}\ \isavar{u}\ \isactrlbold {\isasymcdot}\ {\isacharparenleft}{\kern0pt}\isactrlbold n\isaconst{veb{\isacharunderscore}{\kern0pt}code}\ {\isacharparenleft}{\kern0pt}\isaconst{VPhi}\ \isaconst{VZ}\ {\isacharparenleft}{\kern0pt}\isaconst{vfin}\ {\isadigit{1}}{\isacharparenright}{\kern0pt}\ \isaconst{VZ}{\isacharparenright}{\kern0pt}{\isacharparenright}{\kern0pt}{\isacharparenright}{\kern0pt}{\isasymrbrakk}\ {\isasymLongrightarrow}\ \isaconst{prf{\isacharunderscore}{\kern0pt}derives{\isachardot}{\kern0pt}entails}\ {\isacharparenleft}{\kern0pt}\isaconst{sri{\isacharunderscore}{\kern0pt}host{\isachardot}{\kern0pt}sri{\isacharunderscore}{\kern0pt}derives}\ {\isacharbraceleft}{\kern0pt}{\isadigit{1}}{\isadigit{0}}{\isacharcomma}{\kern0pt}\ {\isadigit{1}}{\isadigit{1}}{\isacharbraceright}{\kern0pt}\ \isaconst{lvnAr}\ {\isacharparenleft}{\kern0pt}\isaconst{lvgAnte}\ \isaconst{sri{\isacharunderscore}{\kern0pt}cnfR}\ {\isacharparenleft}{\kern0pt}\isaconst{lvgKU}\ \isaconst{sri{\isacharunderscore}{\kern0pt}cnfR}{\isacharparenright}{\kern0pt}\ {\isacharparenleft}{\kern0pt}\isaconst{lvgKH}\ \isaconst{sri{\isacharunderscore}{\kern0pt}cnfR}{\isacharparenright}{\kern0pt}{\isacharparenright}{\kern0pt}\ {\isacharparenleft}{\kern0pt}\isaconst{sri{\isacharunderscore}{\kern0pt}tab{\isachardot}{\kern0pt}sgf{\isacharunderscore}{\kern0pt}gfix}\ {\isacharbraceleft}{\kern0pt}{\isadigit{1}}{\isadigit{0}}{\isacharcomma}{\kern0pt}\ {\isadigit{1}}{\isadigit{1}}{\isacharbraceright}{\kern0pt}\ \isaconst{lvnAr}{\isacharparenright}{\kern0pt}\ {\isacharparenleft}{\kern0pt}{\isasymlambda}{\isacharunderscore}{\kern0pt}\ {\isacharunderscore}{\kern0pt}{\isachardot}{\kern0pt}\ {\isacharbrackleft}{\kern0pt}{\isacharbrackright}{\kern0pt}{\isacharparenright}{\kern0pt}{\isacharparenright}{\kern0pt}\ \isavar{{\isasymGamma}}\ {\isacharparenleft}{\kern0pt}\isaconst{lvgAnte}\ \isaconst{sri{\isacharunderscore}{\kern0pt}cnfR}\ {\isacharparenleft}{\kern0pt}\isaconst{lvgKU}\ \isaconst{sri{\isacharunderscore}{\kern0pt}cnfR}{\isacharparenright}{\kern0pt}\ {\isacharparenleft}{\kern0pt}\isaconst{lvgKH}\ \isaconst{sri{\isacharunderscore}{\kern0pt}cnfR}{\isacharparenright}{\kern0pt}\ {\isadigit{1}}{\isadigit{0}}\ {\isacharbrackleft}{\kern0pt}\isactrlbold n\isaconst{veb{\isacharunderscore}{\kern0pt}code}\ {\isacharparenleft}{\kern0pt}\isaconst{VPhi}\ \isaconst{VZ}\ {\isacharparenleft}{\kern0pt}\isaconst{vfin}\ {\isadigit{1}}{\isacharparenright}{\kern0pt}\ \isaconst{VZ}{\isacharparenright}{\kern0pt}{\isacharcomma}{\kern0pt}\ \isaconst{tc{\isadigit{0}}{\isacharunderscore}{\kern0pt}W}\ \isaconst{tc{\isadigit{0}}{\isacharunderscore}{\kern0pt}cS}\ {\isacharparenleft}{\kern0pt}\isaconst{tc{\isadigit{0}}{\isacharunderscore}{\kern0pt}tc}\ \isavar{u}\ \isaconst{tc{\isadigit{0}}{\isacharunderscore}{\kern0pt}cS}{\isacharparenright}{\kern0pt}{\isacharbrackright}{\kern0pt}{\isacharparenright}{\kern0pt}}%
}%
\SNIP{SIGA-Paper-Statements:thm:tcm-mem-fin-om-0}{%
\isakeywordONE{thm}\isamarkupfalse%
\ tcm{\isacharunderscore}{\kern0pt}mem{\isacharunderscore}{\kern0pt}fin{\isacharunderscore}{\kern0pt}om%
\isanewline%
}%
\SNIP{SIGA-Paper-Statements:thm:tcm-mem-fin-om-1}{%
\isa{\isaconst{wfcW}\ {\isacharparenleft}{\kern0pt}\isaconst{wftx}\ {\isacharbraceleft}{\kern0pt}{\isadigit{1}}{\isadigit{0}}{\isacharcomma}{\kern0pt}\ {\isadigit{1}}{\isadigit{1}}{\isacharbraceright}{\kern0pt}{\isacharparenright}{\kern0pt}\ \isavar{{\isasymGamma}}\ {\isasymLongrightarrow}\ \isaconst{prf{\isacharunderscore}{\kern0pt}derives{\isachardot}{\kern0pt}entails}\ {\isacharparenleft}{\kern0pt}\isaconst{sri{\isacharunderscore}{\kern0pt}host{\isachardot}{\kern0pt}sri{\isacharunderscore}{\kern0pt}derives}\ {\isacharbraceleft}{\kern0pt}{\isadigit{1}}{\isadigit{0}}{\isacharcomma}{\kern0pt}\ {\isadigit{1}}{\isadigit{1}}{\isacharbraceright}{\kern0pt}\ \isaconst{lvnAr}\ {\isacharparenleft}{\kern0pt}\isaconst{lvgAnte}\ \isaconst{sri{\isacharunderscore}{\kern0pt}cnfR}\ {\isacharparenleft}{\kern0pt}\isaconst{lvgKU}\ \isaconst{sri{\isacharunderscore}{\kern0pt}cnfR}{\isacharparenright}{\kern0pt}\ {\isacharparenleft}{\kern0pt}\isaconst{lvgKH}\ \isaconst{sri{\isacharunderscore}{\kern0pt}cnfR}{\isacharparenright}{\kern0pt}{\isacharparenright}{\kern0pt}\ {\isacharparenleft}{\kern0pt}\isaconst{sri{\isacharunderscore}{\kern0pt}tab{\isachardot}{\kern0pt}sgf{\isacharunderscore}{\kern0pt}gfix}\ {\isacharbraceleft}{\kern0pt}{\isadigit{1}}{\isadigit{0}}{\isacharcomma}{\kern0pt}\ {\isadigit{1}}{\isadigit{1}}{\isacharbraceright}{\kern0pt}\ \isaconst{lvnAr}{\isacharparenright}{\kern0pt}\ {\isacharparenleft}{\kern0pt}{\isasymlambda}{\isacharunderscore}{\kern0pt}\ {\isacharunderscore}{\kern0pt}{\isachardot}{\kern0pt}\ {\isacharbrackleft}{\kern0pt}{\isacharbrackright}{\kern0pt}{\isacharparenright}{\kern0pt}{\isacharparenright}{\kern0pt}\ \isavar{{\isasymGamma}}\ {\isacharparenleft}{\kern0pt}\isaconst{lvgAnte}\ \isaconst{sri{\isacharunderscore}{\kern0pt}cnfR}\ {\isacharparenleft}{\kern0pt}\isaconst{lvgKU}\ \isaconst{sri{\isacharunderscore}{\kern0pt}cnfR}{\isacharparenright}{\kern0pt}\ {\isacharparenleft}{\kern0pt}\isaconst{lvgKH}\ \isaconst{sri{\isacharunderscore}{\kern0pt}cnfR}{\isacharparenright}{\kern0pt}\ {\isadigit{1}}{\isadigit{0}}\ {\isacharbrackleft}{\kern0pt}\isactrlbold n\isaconst{veb{\isacharunderscore}{\kern0pt}code}\ {\isacharparenleft}{\kern0pt}\isaconst{VPhi}\ \isaconst{VZ}\ {\isacharparenleft}{\kern0pt}\isaconst{vfin}\ {\isadigit{1}}{\isacharparenright}{\kern0pt}\ \isaconst{VZ}{\isacharparenright}{\kern0pt}{\isacharcomma}{\kern0pt}\ \isaconst{tc{\isadigit{0}}{\isacharunderscore}{\kern0pt}W}\ \isaconst{tc{\isadigit{0}}{\isacharunderscore}{\kern0pt}cS}\ {\isacharparenleft}{\kern0pt}\isaconst{tc{\isadigit{0}}{\isacharunderscore}{\kern0pt}tc}\ {\isacharparenleft}{\kern0pt}\isactrlbold n\isaconst{veb{\isacharunderscore}{\kern0pt}code}\ {\isacharparenleft}{\kern0pt}\isaconst{vfin}\ \isavar{n}{\isacharparenright}{\kern0pt}{\isacharparenright}{\kern0pt}\ \isaconst{tc{\isadigit{0}}{\isacharunderscore}{\kern0pt}cS}{\isacharparenright}{\kern0pt}{\isacharbrackright}{\kern0pt}{\isacharparenright}{\kern0pt}}%
}%
\SNIP{SIGA-Paper-Statements:thm:tcm-mem-om-om1-0}{%
\isakeywordONE{thm}\isamarkupfalse%
\ tcm{\isacharunderscore}{\kern0pt}mem{\isacharunderscore}{\kern0pt}om{\isacharunderscore}{\kern0pt}om{\isadigit{1}}%
\isanewline%
}%
\SNIP{SIGA-Paper-Statements:thm:tcm-mem-om-om1-1}{%
\isa{\isaconst{wfcW}\ {\isacharparenleft}{\kern0pt}\isaconst{wftx}\ {\isacharbraceleft}{\kern0pt}{\isadigit{1}}{\isadigit{0}}{\isacharcomma}{\kern0pt}\ {\isadigit{1}}{\isadigit{1}}{\isacharbraceright}{\kern0pt}{\isacharparenright}{\kern0pt}\ \isavar{{\isasymGamma}}\ {\isasymLongrightarrow}\ \isaconst{prf{\isacharunderscore}{\kern0pt}derives{\isachardot}{\kern0pt}entails}\ {\isacharparenleft}{\kern0pt}\isaconst{sri{\isacharunderscore}{\kern0pt}host{\isachardot}{\kern0pt}sri{\isacharunderscore}{\kern0pt}derives}\ {\isacharbraceleft}{\kern0pt}{\isadigit{1}}{\isadigit{0}}{\isacharcomma}{\kern0pt}\ {\isadigit{1}}{\isadigit{1}}{\isacharbraceright}{\kern0pt}\ \isaconst{lvnAr}\ {\isacharparenleft}{\kern0pt}\isaconst{lvgAnte}\ \isaconst{sri{\isacharunderscore}{\kern0pt}cnfR}\ {\isacharparenleft}{\kern0pt}\isaconst{lvgKU}\ \isaconst{sri{\isacharunderscore}{\kern0pt}cnfR}{\isacharparenright}{\kern0pt}\ {\isacharparenleft}{\kern0pt}\isaconst{lvgKH}\ \isaconst{sri{\isacharunderscore}{\kern0pt}cnfR}{\isacharparenright}{\kern0pt}{\isacharparenright}{\kern0pt}\ {\isacharparenleft}{\kern0pt}\isaconst{sri{\isacharunderscore}{\kern0pt}tab{\isachardot}{\kern0pt}sgf{\isacharunderscore}{\kern0pt}gfix}\ {\isacharbraceleft}{\kern0pt}{\isadigit{1}}{\isadigit{0}}{\isacharcomma}{\kern0pt}\ {\isadigit{1}}{\isadigit{1}}{\isacharbraceright}{\kern0pt}\ \isaconst{lvnAr}{\isacharparenright}{\kern0pt}\ {\isacharparenleft}{\kern0pt}{\isasymlambda}{\isacharunderscore}{\kern0pt}\ {\isacharunderscore}{\kern0pt}{\isachardot}{\kern0pt}\ {\isacharbrackleft}{\kern0pt}{\isacharbrackright}{\kern0pt}{\isacharparenright}{\kern0pt}{\isacharparenright}{\kern0pt}\ \isavar{{\isasymGamma}}\ {\isacharparenleft}{\kern0pt}\isaconst{lvgAnte}\ \isaconst{sri{\isacharunderscore}{\kern0pt}cnfR}\ {\isacharparenleft}{\kern0pt}\isaconst{lvgKU}\ \isaconst{sri{\isacharunderscore}{\kern0pt}cnfR}{\isacharparenright}{\kern0pt}\ {\isacharparenleft}{\kern0pt}\isaconst{lvgKH}\ \isaconst{sri{\isacharunderscore}{\kern0pt}cnfR}{\isacharparenright}{\kern0pt}\ {\isadigit{1}}{\isadigit{0}}\ {\isacharbrackleft}{\kern0pt}\isactrlbold n\isaconst{veb{\isacharunderscore}{\kern0pt}code}\ {\isacharparenleft}{\kern0pt}\isaconst{VPhi}\ \isaconst{VZ}\ {\isacharparenleft}{\kern0pt}\isaconst{vfin}\ {\isadigit{1}}{\isacharparenright}{\kern0pt}\ {\isacharparenleft}{\kern0pt}\isaconst{vfin}\ {\isadigit{1}}{\isacharparenright}{\kern0pt}{\isacharparenright}{\kern0pt}{\isacharcomma}{\kern0pt}\ \isaconst{tc{\isadigit{0}}{\isacharunderscore}{\kern0pt}W}\ \isaconst{tc{\isadigit{0}}{\isacharunderscore}{\kern0pt}cS}\ {\isacharparenleft}{\kern0pt}\isaconst{tc{\isadigit{0}}{\isacharunderscore}{\kern0pt}tc}\ {\isacharparenleft}{\kern0pt}\isactrlbold n\isaconst{veb{\isacharunderscore}{\kern0pt}code}\ {\isacharparenleft}{\kern0pt}\isaconst{VPhi}\ \isaconst{VZ}\ {\isacharparenleft}{\kern0pt}\isaconst{vfin}\ {\isadigit{1}}{\isacharparenright}{\kern0pt}\ \isaconst{VZ}{\isacharparenright}{\kern0pt}{\isacharparenright}{\kern0pt}\ \isaconst{tc{\isadigit{0}}{\isacharunderscore}{\kern0pt}cS}{\isacharparenright}{\kern0pt}{\isacharbrackright}{\kern0pt}{\isacharparenright}{\kern0pt}}%
}%
\SNIP{SIGA-Paper-Statements:context:lvg0+3-0}{%
\isakeywordONE{context}\isamarkupfalse%
\ lvg{\isadigit{0}}%
}%
\SNIP{SIGA-Paper-Statements:thm:lcx-IN+1-0}{%
\isakeywordONE{thm}\isamarkupfalse%
\ lcx{\isacharunderscore}{\kern0pt}IN%
\isanewline%
}%
\SNIP{SIGA-Paper-Statements:thm:lcx-IN+1-1}{%
\isa{{\isasymlbrakk}\isaconst{lvg{\isadigit{0}}}\ \isavar{Rv}\ \isavar{Ltv}{\isacharsemicolon}{\kern0pt}\ \isaconst{lvgOK}\ \isavar{Rv}\ \isavar{bd}\ \isavar{a}{\isasymrbrakk}\ {\isasymLongrightarrow}\ \isaconst{c{\isadigit{3}}x{\isacharunderscore}{\kern0pt}trc{\isachardot}{\kern0pt}c{\isadigit{3}}x{\isacharunderscore}{\kern0pt}riIN}\ {\isacharbraceleft}{\kern0pt}{\isadigit{1}}{\isadigit{0}}{\isacharcomma}{\kern0pt}\ {\isadigit{1}}{\isadigit{1}}{\isacharbraceright}{\kern0pt}\ \isaconst{lvnAr}\ {\isacharparenleft}{\kern0pt}\isaconst{lvgAnte}\ \isavar{Rv}\ {\isacharparenleft}{\kern0pt}\isaconst{lvgKU}\ \isavar{Rv}{\isacharparenright}{\kern0pt}\ {\isacharparenleft}{\kern0pt}\isaconst{lvgKH}\ \isavar{Rv}{\isacharparenright}{\kern0pt}{\isacharparenright}{\kern0pt}\ \isavar{bd}\ {\isacharparenleft}{\kern0pt}\isaconst{c{\isadigit{3}}xPhi}\ {\isacharparenleft}{\kern0pt}\isaconst{lvgS}\ \isavar{Rv}\ {\isacharparenleft}{\kern0pt}\isaconst{lvgKU}\ \isavar{Rv}{\isacharparenright}{\kern0pt}\ {\isacharparenleft}{\kern0pt}\isaconst{lvgKH}\ \isavar{Rv}{\isacharparenright}{\kern0pt}\ {\isacharparenleft}{\kern0pt}\isactrlbold n\isavar{a}{\isacharparenright}{\kern0pt}\ {\isacharparenleft}{\kern0pt}\isactrlbold n\isavar{a}{\isacharparenright}{\kern0pt}{\isacharparenright}{\kern0pt}{\isacharparenright}{\kern0pt}\ {\isacharparenleft}{\kern0pt}\isaconst{lvgS}\ \isavar{Rv}\ {\isacharparenleft}{\kern0pt}\isaconst{lvgKU}\ \isavar{Rv}{\isacharparenright}{\kern0pt}\ {\isacharparenleft}{\kern0pt}\isaconst{lvgKH}\ \isavar{Rv}{\isacharparenright}{\kern0pt}\ {\isacharparenleft}{\kern0pt}\isactrlbold n\isavar{a}{\isacharparenright}{\kern0pt}\ {\isacharparenleft}{\kern0pt}\isactrlbold n\isavar{a}{\isacharparenright}{\kern0pt}{\isacharparenright}{\kern0pt}}%
}%
\SNIP{SIGA-Paper-Statements:thm:lvgOK-B+1-0}{%
\isakeywordONE{thm}\isamarkupfalse%
\ lvgOK{\isacharunderscore}{\kern0pt}B%
\isanewline%
}%
\SNIP{SIGA-Paper-Statements:thm:lvgOK-B+1-1}{%
\isa{{\isasymlbrakk}\isaconst{lvg{\isadigit{0}}}\ \isavar{Rv}\ \isavar{Ltv}{\isacharsemicolon}{\kern0pt}\ \isavar{n}\ {\isacharequal}{\kern0pt}\ \isavar{c}\ {\isasymor}\ \isavar{Ltv}\ \isavar{n}\ \isavar{c}{\isasymrbrakk}\ {\isasymLongrightarrow}\ \isaconst{lvgOK}\ \isavar{Rv}\ {\isacharparenleft}{\kern0pt}\isaconst{lvgB}\ \isavar{Rv}\ \isavar{c}{\isacharparenright}{\kern0pt}\ \isavar{n}}%
}%
\SNIP{SIGA-Paper-Statements:thm:lvg-OK-kit+1-0}{%
\isakeywordONE{thm}\isamarkupfalse%
\ lvg{\isacharunderscore}{\kern0pt}OK{\isacharunderscore}{\kern0pt}kit%
\isanewline%
}%
\SNIP{SIGA-Paper-Statements:thm:lvg-OK-kit+1-1}{%
\isa{{\isasymlbrakk}\isaconst{lvg{\isadigit{0}}}\ \isavar{Rv}\ \isavar{Ltv}{\isacharsemicolon}{\kern0pt}\ \isaconst{lvgOK}\ \isavar{Rv}\ \isavar{bd}\ \isavar{b}{\isacharsemicolon}{\kern0pt}\ \isavar{Ltv}\ \isavar{a}\ \isavar{b}{\isasymrbrakk}\ {\isasymLongrightarrow}\ {\isasymforall}\isabound{{\isasymGamma}}\ \isabound{k}\ \isabound{vs}{\isachardot}{\kern0pt}\ \isabound{k}\ {\isasymin}\ {\isacharbraceleft}{\kern0pt}{\isadigit{1}}{\isadigit{0}}{\isacharcomma}{\kern0pt}\ {\isadigit{1}}{\isadigit{1}}{\isacharbraceright}{\kern0pt}\ {\isasymlongrightarrow}\ {\isacharparenleft}{\kern0pt}{\isasymforall}\isabound{{\isasymphi}}{\isasymin}\isaconst{set}\ {\isacharparenleft}{\kern0pt}\isavar{bd}\ \isabound{k}\ {\isacharparenleft}{\kern0pt}\isactrlbold n\isavar{a}\ {\isacharhash}{\kern0pt}\ \isabound{vs}{\isacharparenright}{\kern0pt}{\isacharparenright}{\kern0pt}{\isachardot}{\kern0pt}\ \isaconst{prf{\isacharunderscore}{\kern0pt}derives{\isachardot}{\kern0pt}entails}\ {\isacharparenleft}{\kern0pt}\isaconst{sri{\isacharunderscore}{\kern0pt}host{\isachardot}{\kern0pt}sri{\isacharunderscore}{\kern0pt}derives}\ {\isacharbraceleft}{\kern0pt}{\isadigit{1}}{\isadigit{0}}{\isacharcomma}{\kern0pt}\ {\isadigit{1}}{\isadigit{1}}{\isacharbraceright}{\kern0pt}\ \isaconst{lvnAr}\ {\isacharparenleft}{\kern0pt}\isaconst{lvgAnte}\ \isavar{Rv}\ {\isacharparenleft}{\kern0pt}\isaconst{lvgKU}\ \isavar{Rv}{\isacharparenright}{\kern0pt}\ {\isacharparenleft}{\kern0pt}\isaconst{lvgKH}\ \isavar{Rv}{\isacharparenright}{\kern0pt}{\isacharparenright}{\kern0pt}\ {\isacharparenleft}{\kern0pt}\isaconst{sri{\isacharunderscore}{\kern0pt}tab{\isachardot}{\kern0pt}sgf{\isacharunderscore}{\kern0pt}gfix}\ {\isacharbraceleft}{\kern0pt}{\isadigit{1}}{\isadigit{0}}{\isacharcomma}{\kern0pt}\ {\isadigit{1}}{\isadigit{1}}{\isacharbraceright}{\kern0pt}\ \isaconst{lvnAr}{\isacharparenright}{\kern0pt}\ \isavar{bd}{\isacharparenright}{\kern0pt}\ \isabound{{\isasymGamma}}\ \isabound{{\isasymphi}}{\isacharparenright}{\kern0pt}}%
}%
\SNIP{SIGA-Paper-Statements:thm:lvg-goedel2+1-0}{%
\isakeywordONE{thm}\isamarkupfalse%
\ lvg{\isacharunderscore}{\kern0pt}goedel{\isadigit{2}}%
\isanewline%
}%
\SNIP{SIGA-Paper-Statements:thm:lvg-goedel2+1-1}{%
\isa{{\isasymlbrakk}\isaconst{lvg{\isadigit{0}}}\ \isavar{Rv}\ \isavar{Ltv}{\isacharsemicolon}{\kern0pt}\ \isaconst{sri{\isacharunderscore}{\kern0pt}ordv}\ {\isacharparenleft}{\kern0pt}{\isasymlambda}{\isacharunderscore}{\kern0pt}{\isachardot}{\kern0pt}\ \isavar{Ltv}{\isacharparenright}{\kern0pt}\ {\isacharparenleft}{\kern0pt}{\isasymlambda}{\isacharunderscore}{\kern0pt}{\isachardot}{\kern0pt}\ \isavar{Rv}{\isacharparenright}{\kern0pt}{\isasymrbrakk}\ {\isasymLongrightarrow}\ {\isasymnot}\ \isaconst{prf{\isacharunderscore}{\kern0pt}derives{\isachardot}{\kern0pt}entails}\ {\isacharparenleft}{\kern0pt}\isaconst{sri{\isacharunderscore}{\kern0pt}host{\isachardot}{\kern0pt}sri{\isacharunderscore}{\kern0pt}derives}\ {\isacharbraceleft}{\kern0pt}{\isadigit{1}}{\isadigit{0}}{\isacharcomma}{\kern0pt}\ {\isadigit{1}}{\isadigit{1}}{\isacharbraceright}{\kern0pt}\ \isaconst{lvnAr}\ {\isacharparenleft}{\kern0pt}\isaconst{lvgAnte}\ \isavar{Rv}\ {\isacharparenleft}{\kern0pt}\isaconst{lvgKU}\ \isavar{Rv}{\isacharparenright}{\kern0pt}\ {\isacharparenleft}{\kern0pt}\isaconst{lvgKH}\ \isavar{Rv}{\isacharparenright}{\kern0pt}{\isacharparenright}{\kern0pt}\ {\isacharparenleft}{\kern0pt}\isaconst{sri{\isacharunderscore}{\kern0pt}tab{\isachardot}{\kern0pt}sgf{\isacharunderscore}{\kern0pt}gfix}\ {\isacharbraceleft}{\kern0pt}{\isadigit{1}}{\isadigit{0}}{\isacharcomma}{\kern0pt}\ {\isadigit{1}}{\isadigit{1}}{\isacharbraceright}{\kern0pt}\ \isaconst{lvnAr}{\isacharparenright}{\kern0pt}\ {\isacharparenleft}{\kern0pt}\isaconst{lvgB}\ \isavar{Rv}\ \isavar{a}{\isacharparenright}{\kern0pt}{\isacharparenright}{\kern0pt}\ {\isasymemptyset}\ {\isacharparenleft}{\kern0pt}\isaconst{lvgCon}\ \isavar{Rv}\ \isavar{a}{\isacharparenright}{\kern0pt}}%
}%
\SNIP{SIGA-Paper-Statements:context:lvg+5-0}{%
\isakeywordONE{context}\isamarkupfalse%
\ lvg%
}%
\SNIP{SIGA-Paper-Statements:thm:lvg-step-cond+1-0}{%
\isakeywordONE{thm}\isamarkupfalse%
\ lvg{\isacharunderscore}{\kern0pt}step{\isacharunderscore}{\kern0pt}cond%
\isanewline%
}%
\SNIP{SIGA-Paper-Statements:thm:lvg-step-cond+1-1}{%
\isa{{\isasymlbrakk}\isaconst{lvg}\ \isavar{Rv}\ \isavar{Ltv}\ \isavar{Dv}{\isacharsemicolon}{\kern0pt}\ \isaconst{lvgAccLaw}\ \isavar{Rv}{\isacharsemicolon}{\kern0pt}\ \isaconst{lvgOK}\ \isavar{Rv}\ \isavar{bd}\ \isavar{a}{\isacharsemicolon}{\kern0pt}\ {\isasymforall}\isabound{{\isasymGamma}}\ \isabound{k}\ \isabound{vs}{\isachardot}{\kern0pt}\ \isabound{k}\ {\isasymin}\ {\isacharbraceleft}{\kern0pt}{\isadigit{1}}{\isadigit{0}}{\isacharcomma}{\kern0pt}\ {\isadigit{1}}{\isadigit{1}}{\isacharbraceright}{\kern0pt}\ {\isasymlongrightarrow}\ {\isacharparenleft}{\kern0pt}{\isasymforall}\isabound{{\isasymphi}}{\isasymin}\isaconst{set}\ {\isacharparenleft}{\kern0pt}\isavar{bd}\ \isabound{k}\ {\isacharparenleft}{\kern0pt}\isactrlbold n\isavar{a}\ {\isacharhash}{\kern0pt}\ \isabound{vs}{\isacharparenright}{\kern0pt}{\isacharparenright}{\kern0pt}{\isachardot}{\kern0pt}\ \isaconst{prf{\isacharunderscore}{\kern0pt}derives{\isachardot}{\kern0pt}entails}\ {\isacharparenleft}{\kern0pt}\isaconst{sri{\isacharunderscore}{\kern0pt}host{\isachardot}{\kern0pt}sri{\isacharunderscore}{\kern0pt}derives}\ {\isacharbraceleft}{\kern0pt}{\isadigit{1}}{\isadigit{0}}{\isacharcomma}{\kern0pt}\ {\isadigit{1}}{\isadigit{1}}{\isacharbraceright}{\kern0pt}\ \isaconst{lvnAr}\ {\isacharparenleft}{\kern0pt}\isaconst{lvgAnte}\ \isavar{Rv}\ {\isacharparenleft}{\kern0pt}\isaconst{lvgKU}\ \isavar{Rv}{\isacharparenright}{\kern0pt}\ {\isacharparenleft}{\kern0pt}\isaconst{lvgKH}\ \isavar{Rv}{\isacharparenright}{\kern0pt}{\isacharparenright}{\kern0pt}\ {\isacharparenleft}{\kern0pt}\isaconst{sri{\isacharunderscore}{\kern0pt}tab{\isachardot}{\kern0pt}sgf{\isacharunderscore}{\kern0pt}gfix}\ {\isacharbraceleft}{\kern0pt}{\isadigit{1}}{\isadigit{0}}{\isacharcomma}{\kern0pt}\ {\isadigit{1}}{\isadigit{1}}{\isacharbraceright}{\kern0pt}\ \isaconst{lvnAr}{\isacharparenright}{\kern0pt}\ \isavar{bd}{\isacharparenright}{\kern0pt}\ \isabound{{\isasymGamma}}\ \isabound{{\isasymphi}}{\isacharparenright}{\kern0pt}{\isacharsemicolon}{\kern0pt}\ \isaconst{c{\isadigit{3}}x{\isacharunderscore}{\kern0pt}trc{\isachardot}{\kern0pt}c{\isadigit{3}}x{\isacharunderscore}{\kern0pt}riIN}\ {\isacharbraceleft}{\kern0pt}{\isadigit{1}}{\isadigit{0}}{\isacharcomma}{\kern0pt}\ {\isadigit{1}}{\isadigit{1}}{\isacharbraceright}{\kern0pt}\ \isaconst{lvnAr}\ {\isacharparenleft}{\kern0pt}\isaconst{lvgAnte}\ \isavar{Rv}\ {\isacharparenleft}{\kern0pt}\isaconst{lvgKU}\ \isavar{Rv}{\isacharparenright}{\kern0pt}\ {\isacharparenleft}{\kern0pt}\isaconst{lvgKH}\ \isavar{Rv}{\isacharparenright}{\kern0pt}{\isacharparenright}{\kern0pt}\ \isavar{bd}\ {\isacharparenleft}{\kern0pt}\isaconst{c{\isadigit{3}}xPhi}\ {\isacharparenleft}{\kern0pt}\isaconst{lvgS}\ \isavar{Rv}\ {\isacharparenleft}{\kern0pt}\isaconst{lvgKU}\ \isavar{Rv}{\isacharparenright}{\kern0pt}\ {\isacharparenleft}{\kern0pt}\isaconst{lvgKH}\ \isavar{Rv}{\isacharparenright}{\kern0pt}\ {\isacharparenleft}{\kern0pt}\isactrlbold n\isavar{a}{\isacharparenright}{\kern0pt}\ {\isacharparenleft}{\kern0pt}\isactrlbold n\isavar{a}{\isacharparenright}{\kern0pt}{\isacharparenright}{\kern0pt}{\isacharparenright}{\kern0pt}\ {\isacharparenleft}{\kern0pt}\isaconst{lvgS}\ \isavar{Rv}\ {\isacharparenleft}{\kern0pt}\isaconst{lvgKU}\ \isavar{Rv}{\isacharparenright}{\kern0pt}\ {\isacharparenleft}{\kern0pt}\isaconst{lvgKH}\ \isavar{Rv}{\isacharparenright}{\kern0pt}\ {\isacharparenleft}{\kern0pt}\isactrlbold n\isavar{a}{\isacharparenright}{\kern0pt}\ {\isacharparenleft}{\kern0pt}\isactrlbold n\isavar{a}{\isacharparenright}{\kern0pt}{\isacharparenright}{\kern0pt}{\isacharsemicolon}{\kern0pt}\ \isaconst{c{\isadigit{3}}x{\isacharunderscore}{\kern0pt}trc{\isachardot}{\kern0pt}c{\isadigit{3}}x{\isacharunderscore}{\kern0pt}riCO}\ {\isacharbraceleft}{\kern0pt}{\isadigit{1}}{\isadigit{0}}{\isacharcomma}{\kern0pt}\ {\isadigit{1}}{\isadigit{1}}{\isacharbraceright}{\kern0pt}\ \isaconst{lvnAr}\ {\isacharparenleft}{\kern0pt}\isaconst{lvgAnte}\ \isavar{Rv}\ {\isacharparenleft}{\kern0pt}\isaconst{lvgKU}\ \isavar{Rv}{\isacharparenright}{\kern0pt}\ {\isacharparenleft}{\kern0pt}\isaconst{lvgKH}\ \isavar{Rv}{\isacharparenright}{\kern0pt}{\isacharparenright}{\kern0pt}\ \isavar{bd}\ {\isacharparenleft}{\kern0pt}\isaconst{c{\isadigit{3}}xPhi}\ {\isacharparenleft}{\kern0pt}\isaconst{lvgS}\ \isavar{Rv}\ {\isacharparenleft}{\kern0pt}\isaconst{lvgKU}\ \isavar{Rv}{\isacharparenright}{\kern0pt}\ {\isacharparenleft}{\kern0pt}\isaconst{lvgKH}\ \isavar{Rv}{\isacharparenright}{\kern0pt}\ {\isacharparenleft}{\kern0pt}\isactrlbold n\isavar{a}{\isacharparenright}{\kern0pt}\ {\isacharparenleft}{\kern0pt}\isactrlbold n\isavar{a}{\isacharparenright}{\kern0pt}{\isacharparenright}{\kern0pt}{\isacharparenright}{\kern0pt}\ {\isacharparenleft}{\kern0pt}\isaconst{lvgS}\ \isavar{Rv}\ {\isacharparenleft}{\kern0pt}\isaconst{lvgKU}\ \isavar{Rv}{\isacharparenright}{\kern0pt}\ {\isacharparenleft}{\kern0pt}\isaconst{lvgKH}\ \isavar{Rv}{\isacharparenright}{\kern0pt}\ {\isacharparenleft}{\kern0pt}\isactrlbold n\isavar{a}{\isacharparenright}{\kern0pt}\ {\isacharparenleft}{\kern0pt}\isactrlbold n\isavar{a}{\isacharparenright}{\kern0pt}{\isacharparenright}{\kern0pt}{\isasymrbrakk}\ {\isasymLongrightarrow}\ \isaconst{prf{\isacharunderscore}{\kern0pt}derives{\isachardot}{\kern0pt}entails}\ {\isacharparenleft}{\kern0pt}\isaconst{sri{\isacharunderscore}{\kern0pt}host{\isachardot}{\kern0pt}sri{\isacharunderscore}{\kern0pt}derives}\ {\isacharbraceleft}{\kern0pt}{\isadigit{1}}{\isadigit{0}}{\isacharcomma}{\kern0pt}\ {\isadigit{1}}{\isadigit{1}}{\isacharbraceright}{\kern0pt}\ \isaconst{lvnAr}\ {\isacharparenleft}{\kern0pt}\isaconst{lvgAnte}\ \isavar{Rv}\ {\isacharparenleft}{\kern0pt}\isaconst{lvgKU}\ \isavar{Rv}{\isacharparenright}{\kern0pt}\ {\isacharparenleft}{\kern0pt}\isaconst{lvgKH}\ \isavar{Rv}{\isacharparenright}{\kern0pt}{\isacharparenright}{\kern0pt}\ {\isacharparenleft}{\kern0pt}\isaconst{sri{\isacharunderscore}{\kern0pt}tab{\isachardot}{\kern0pt}sgf{\isacharunderscore}{\kern0pt}gfix}\ {\isacharbraceleft}{\kern0pt}{\isadigit{1}}{\isadigit{0}}{\isacharcomma}{\kern0pt}\ {\isadigit{1}}{\isadigit{1}}{\isacharbraceright}{\kern0pt}\ \isaconst{lvnAr}{\isacharparenright}{\kern0pt}\ \isavar{bd}{\isacharparenright}{\kern0pt}\ {\isasymemptyset}\ {\isacharparenleft}{\kern0pt}\isaconst{lvgCon}\ \isavar{Rv}\ \isavar{a}{\isacharparenright}{\kern0pt}}%
}%
\SNIP{SIGA-Paper-Statements:thm:lcx-CO+1-0}{%
\isakeywordONE{thm}\isamarkupfalse%
\ lcx{\isacharunderscore}{\kern0pt}CO%
\isanewline%
}%
\SNIP{SIGA-Paper-Statements:thm:lcx-CO+1-1}{%
\isa{{\isasymlbrakk}\isaconst{lvg}\ \isavar{Rv}\ \isavar{Ltv}\ \isavar{Dv}{\isacharsemicolon}{\kern0pt}\ \isaconst{lvgAccLaw}\ \isavar{Rv}{\isacharsemicolon}{\kern0pt}\ \isaconst{lvgb}\ \isavar{Rv}\ \isavar{Ltv}{\isacharsemicolon}{\kern0pt}\ \isaconst{lvgOK}\ \isavar{Rv}\ \isavar{bd}\ \isavar{a}{\isasymrbrakk}\ {\isasymLongrightarrow}\ \isaconst{c{\isadigit{3}}x{\isacharunderscore}{\kern0pt}trc{\isachardot}{\kern0pt}c{\isadigit{3}}x{\isacharunderscore}{\kern0pt}riCO}\ {\isacharbraceleft}{\kern0pt}{\isadigit{1}}{\isadigit{0}}{\isacharcomma}{\kern0pt}\ {\isadigit{1}}{\isadigit{1}}{\isacharbraceright}{\kern0pt}\ \isaconst{lvnAr}\ {\isacharparenleft}{\kern0pt}\isaconst{lvgAnte}\ \isavar{Rv}\ {\isacharparenleft}{\kern0pt}\isaconst{lvgKU}\ \isavar{Rv}{\isacharparenright}{\kern0pt}\ {\isacharparenleft}{\kern0pt}\isaconst{lvgKH}\ \isavar{Rv}{\isacharparenright}{\kern0pt}{\isacharparenright}{\kern0pt}\ \isavar{bd}\ {\isacharparenleft}{\kern0pt}\isaconst{c{\isadigit{3}}xPhi}\ {\isacharparenleft}{\kern0pt}\isaconst{lvgS}\ \isavar{Rv}\ {\isacharparenleft}{\kern0pt}\isaconst{lvgKU}\ \isavar{Rv}{\isacharparenright}{\kern0pt}\ {\isacharparenleft}{\kern0pt}\isaconst{lvgKH}\ \isavar{Rv}{\isacharparenright}{\kern0pt}\ {\isacharparenleft}{\kern0pt}\isactrlbold n\isavar{a}{\isacharparenright}{\kern0pt}\ {\isacharparenleft}{\kern0pt}\isactrlbold n\isavar{a}{\isacharparenright}{\kern0pt}{\isacharparenright}{\kern0pt}{\isacharparenright}{\kern0pt}\ {\isacharparenleft}{\kern0pt}\isaconst{lvgS}\ \isavar{Rv}\ {\isacharparenleft}{\kern0pt}\isaconst{lvgKU}\ \isavar{Rv}{\isacharparenright}{\kern0pt}\ {\isacharparenleft}{\kern0pt}\isaconst{lvgKH}\ \isavar{Rv}{\isacharparenright}{\kern0pt}\ {\isacharparenleft}{\kern0pt}\isactrlbold n\isavar{a}{\isacharparenright}{\kern0pt}\ {\isacharparenleft}{\kern0pt}\isactrlbold n\isavar{a}{\isacharparenright}{\kern0pt}{\isacharparenright}{\kern0pt}}%
}%
\SNIP{SIGA-Paper-Statements:thm:lcx-X+1-0}{%
\isakeywordONE{thm}\isamarkupfalse%
\ lcx{\isacharunderscore}{\kern0pt}X%
\isanewline%
}%
\SNIP{SIGA-Paper-Statements:thm:lcx-X+1-1}{%
\isa{{\isasymlbrakk}\isaconst{lvg}\ \isavar{Rv}\ \isavar{Ltv}\ \isavar{Dv}{\isacharsemicolon}{\kern0pt}\ \isaconst{lvgAccLaw}\ \isavar{Rv}{\isacharsemicolon}{\kern0pt}\ \isaconst{lvgb}\ \isavar{Rv}\ \isavar{Ltv}{\isacharsemicolon}{\kern0pt}\ \isaconst{lvgOK}\ \isavar{Rv}\ \isavar{bd}\ \isavar{a}{\isacharsemicolon}{\kern0pt}\ \isaconst{wfcW}\ {\isacharparenleft}{\kern0pt}\isaconst{wftx}\ {\isacharbraceleft}{\kern0pt}{\isadigit{1}}{\isadigit{0}}{\isacharcomma}{\kern0pt}\ {\isadigit{1}}{\isadigit{1}}{\isacharbraceright}{\kern0pt}{\isacharparenright}{\kern0pt}\ \isavar{{\isasymDelta}}{\isacharsemicolon}{\kern0pt}\ \isaconst{wft}\ \isavar{w}{\isacharsemicolon}{\kern0pt}\ \isaconst{wft}\ \isavar{c}{\isacharsemicolon}{\kern0pt}\ \isaconst{prf{\isacharunderscore}{\kern0pt}derives{\isachardot}{\kern0pt}entails}\ {\isacharparenleft}{\kern0pt}\isaconst{sri{\isacharunderscore}{\kern0pt}host{\isachardot}{\kern0pt}sri{\isacharunderscore}{\kern0pt}derives}\ {\isacharbraceleft}{\kern0pt}{\isadigit{1}}{\isadigit{0}}{\isacharcomma}{\kern0pt}\ {\isadigit{1}}{\isadigit{1}}{\isacharbraceright}{\kern0pt}\ \isaconst{lvnAr}\ {\isacharparenleft}{\kern0pt}\isaconst{lvgAnte}\ \isavar{Rv}\ {\isacharparenleft}{\kern0pt}\isaconst{lvgKU}\ \isavar{Rv}{\isacharparenright}{\kern0pt}\ {\isacharparenleft}{\kern0pt}\isaconst{lvgKH}\ \isavar{Rv}{\isacharparenright}{\kern0pt}{\isacharparenright}{\kern0pt}\ {\isacharparenleft}{\kern0pt}\isaconst{sri{\isacharunderscore}{\kern0pt}tab{\isachardot}{\kern0pt}sgf{\isacharunderscore}{\kern0pt}gfix}\ {\isacharbraceleft}{\kern0pt}{\isadigit{1}}{\isadigit{0}}{\isacharcomma}{\kern0pt}\ {\isadigit{1}}{\isadigit{1}}{\isacharbraceright}{\kern0pt}\ \isaconst{lvnAr}{\isacharparenright}{\kern0pt}\ \isavar{bd}{\isacharparenright}{\kern0pt}\ \isavar{{\isasymDelta}}\ {\isacharparenleft}{\kern0pt}\isavar{w}\ \isactrlbold N{\isacharparenright}{\kern0pt}{\isacharsemicolon}{\kern0pt}\ \isaconst{prf{\isacharunderscore}{\kern0pt}derives{\isachardot}{\kern0pt}entails}\ {\isacharparenleft}{\kern0pt}\isaconst{sri{\isacharunderscore}{\kern0pt}host{\isachardot}{\kern0pt}sri{\isacharunderscore}{\kern0pt}derives}\ {\isacharbraceleft}{\kern0pt}{\isadigit{1}}{\isadigit{0}}{\isacharcomma}{\kern0pt}\ {\isadigit{1}}{\isadigit{1}}{\isacharbraceright}{\kern0pt}\ \isaconst{lvnAr}\ {\isacharparenleft}{\kern0pt}\isaconst{lvgAnte}\ \isavar{Rv}\ {\isacharparenleft}{\kern0pt}\isaconst{lvgKU}\ \isavar{Rv}{\isacharparenright}{\kern0pt}\ {\isacharparenleft}{\kern0pt}\isaconst{lvgKH}\ \isavar{Rv}{\isacharparenright}{\kern0pt}{\isacharparenright}{\kern0pt}\ {\isacharparenleft}{\kern0pt}\isaconst{sri{\isacharunderscore}{\kern0pt}tab{\isachardot}{\kern0pt}sgf{\isacharunderscore}{\kern0pt}gfix}\ {\isacharbraceleft}{\kern0pt}{\isadigit{1}}{\isadigit{0}}{\isacharcomma}{\kern0pt}\ {\isadigit{1}}{\isadigit{1}}{\isacharbraceright}{\kern0pt}\ \isaconst{lvnAr}{\isacharparenright}{\kern0pt}\ \isavar{bd}{\isacharparenright}{\kern0pt}\ \isavar{{\isasymDelta}}\ {\isacharparenleft}{\kern0pt}\isavar{c}\ \isactrlbold N{\isacharparenright}{\kern0pt}{\isacharsemicolon}{\kern0pt}\ \isaconst{prf{\isacharunderscore}{\kern0pt}derives{\isachardot}{\kern0pt}entails}\ {\isacharparenleft}{\kern0pt}\isaconst{sri{\isacharunderscore}{\kern0pt}host{\isachardot}{\kern0pt}sri{\isacharunderscore}{\kern0pt}derives}\ {\isacharbraceleft}{\kern0pt}{\isadigit{1}}{\isadigit{0}}{\isacharcomma}{\kern0pt}\ {\isadigit{1}}{\isadigit{1}}{\isacharbraceright}{\kern0pt}\ \isaconst{lvnAr}\ {\isacharparenleft}{\kern0pt}\isaconst{lvgAnte}\ \isavar{Rv}\ {\isacharparenleft}{\kern0pt}\isaconst{lvgKU}\ \isavar{Rv}{\isacharparenright}{\kern0pt}\ {\isacharparenleft}{\kern0pt}\isaconst{lvgKH}\ \isavar{Rv}{\isacharparenright}{\kern0pt}{\isacharparenright}{\kern0pt}\ {\isacharparenleft}{\kern0pt}\isaconst{sri{\isacharunderscore}{\kern0pt}tab{\isachardot}{\kern0pt}sgf{\isacharunderscore}{\kern0pt}gfix}\ {\isacharbraceleft}{\kern0pt}{\isadigit{1}}{\isadigit{0}}{\isacharcomma}{\kern0pt}\ {\isadigit{1}}{\isadigit{1}}{\isacharbraceright}{\kern0pt}\ \isaconst{lvnAr}{\isacharparenright}{\kern0pt}\ \isavar{bd}{\isacharparenright}{\kern0pt}\ \isavar{{\isasymDelta}}\ {\isacharparenleft}{\kern0pt}\isaconst{lvgT}\ \isavar{Rv}\ {\isacharparenleft}{\kern0pt}\isaconst{lvgKU}\ \isavar{Rv}{\isacharparenright}{\kern0pt}\ {\isacharparenleft}{\kern0pt}\isaconst{lvgKH}\ \isavar{Rv}{\isacharparenright}{\kern0pt}\ \isavar{a}\ \isactrlbold {\isasymcdot}\ \isaconst{lvw{\isacharunderscore}{\kern0pt}GPg}\ \isavar{Rv}\ \isavar{w}\ \isavar{c}{\isacharparenright}{\kern0pt}{\isasymrbrakk}\ {\isasymLongrightarrow}\ \isaconst{prf{\isacharunderscore}{\kern0pt}derives{\isachardot}{\kern0pt}entails}\ {\isacharparenleft}{\kern0pt}\isaconst{sri{\isacharunderscore}{\kern0pt}host{\isachardot}{\kern0pt}sri{\isacharunderscore}{\kern0pt}derives}\ {\isacharbraceleft}{\kern0pt}{\isadigit{1}}{\isadigit{0}}{\isacharcomma}{\kern0pt}\ {\isadigit{1}}{\isadigit{1}}{\isacharbraceright}{\kern0pt}\ \isaconst{lvnAr}\ {\isacharparenleft}{\kern0pt}\isaconst{lvgAnte}\ \isavar{Rv}\ {\isacharparenleft}{\kern0pt}\isaconst{lvgKU}\ \isavar{Rv}{\isacharparenright}{\kern0pt}\ {\isacharparenleft}{\kern0pt}\isaconst{lvgKH}\ \isavar{Rv}{\isacharparenright}{\kern0pt}{\isacharparenright}{\kern0pt}\ {\isacharparenleft}{\kern0pt}\isaconst{sri{\isacharunderscore}{\kern0pt}tab{\isachardot}{\kern0pt}sgf{\isacharunderscore}{\kern0pt}gfix}\ {\isacharbraceleft}{\kern0pt}{\isadigit{1}}{\isadigit{0}}{\isacharcomma}{\kern0pt}\ {\isadigit{1}}{\isadigit{1}}{\isacharbraceright}{\kern0pt}\ \isaconst{lvnAr}{\isacharparenright}{\kern0pt}\ \isavar{bd}{\isacharparenright}{\kern0pt}\ \isavar{{\isasymDelta}}\ {\isacharparenleft}{\kern0pt}\isaconst{lvgTO}\ \isavar{Rv}\ {\isacharparenleft}{\kern0pt}\isaconst{lvgKU}\ \isavar{Rv}{\isacharparenright}{\kern0pt}\ {\isacharparenleft}{\kern0pt}\isaconst{lvgKH}\ \isavar{Rv}{\isacharparenright}{\kern0pt}\ \isavar{w}\ \isactrlbold {\isasymcdot}\ \isavar{c}{\isacharparenright}{\kern0pt}}%
}%
\SNIP{SIGA-Paper-Statements:thm:lcx-conj-in+1-0}{%
\isakeywordONE{thm}\isamarkupfalse%
\ lcx{\isacharunderscore}{\kern0pt}conj{\isacharunderscore}{\kern0pt}in%
\isanewline%
}%
\SNIP{SIGA-Paper-Statements:thm:lcx-conj-in+1-1}{%
\isa{{\isasymlbrakk}\isaconst{lvg}\ \isavar{Rv}\ \isavar{Ltv}\ \isavar{Dv}{\isacharsemicolon}{\kern0pt}\ \isaconst{lvgAccLaw}\ \isavar{Rv}{\isacharsemicolon}{\kern0pt}\ \isaconst{lvgb}\ \isavar{Rv}\ \isavar{Ltv}{\isacharsemicolon}{\kern0pt}\ \isaconst{lvgOK}\ \isavar{Rv}\ \isavar{bd}\ \isavar{a}{\isacharsemicolon}{\kern0pt}\ \isaconst{wfcW}\ {\isacharparenleft}{\kern0pt}\isaconst{wftx}\ {\isacharbraceleft}{\kern0pt}{\isadigit{1}}{\isadigit{0}}{\isacharcomma}{\kern0pt}\ {\isadigit{1}}{\isadigit{1}}{\isacharbraceright}{\kern0pt}{\isacharparenright}{\kern0pt}\ \isavar{{\isasymTheta}}{\isacharsemicolon}{\kern0pt}\ \isaconst{wft}\ \isavar{w}{\isacharsemicolon}{\kern0pt}\ \isaconst{wft}\ \isavar{x}{\isacharsemicolon}{\kern0pt}\ \isaconst{prf{\isacharunderscore}{\kern0pt}derives{\isachardot}{\kern0pt}entails}\ {\isacharparenleft}{\kern0pt}\isaconst{sri{\isacharunderscore}{\kern0pt}host{\isachardot}{\kern0pt}sri{\isacharunderscore}{\kern0pt}derives}\ {\isacharbraceleft}{\kern0pt}{\isadigit{1}}{\isadigit{0}}{\isacharcomma}{\kern0pt}\ {\isadigit{1}}{\isadigit{1}}{\isacharbraceright}{\kern0pt}\ \isaconst{lvnAr}\ {\isacharparenleft}{\kern0pt}\isaconst{lvgAnte}\ \isavar{Rv}\ {\isacharparenleft}{\kern0pt}\isaconst{lvgKU}\ \isavar{Rv}{\isacharparenright}{\kern0pt}\ {\isacharparenleft}{\kern0pt}\isaconst{lvgKH}\ \isavar{Rv}{\isacharparenright}{\kern0pt}{\isacharparenright}{\kern0pt}\ {\isacharparenleft}{\kern0pt}\isaconst{sri{\isacharunderscore}{\kern0pt}tab{\isachardot}{\kern0pt}sgf{\isacharunderscore}{\kern0pt}gfix}\ {\isacharbraceleft}{\kern0pt}{\isadigit{1}}{\isadigit{0}}{\isacharcomma}{\kern0pt}\ {\isadigit{1}}{\isadigit{1}}{\isacharbraceright}{\kern0pt}\ \isaconst{lvnAr}{\isacharparenright}{\kern0pt}\ \isavar{bd}{\isacharparenright}{\kern0pt}\ \isavar{{\isasymTheta}}\ {\isacharparenleft}{\kern0pt}\isavar{w}\ \isactrlbold N{\isacharparenright}{\kern0pt}{\isacharsemicolon}{\kern0pt}\ \isaconst{prf{\isacharunderscore}{\kern0pt}derives{\isachardot}{\kern0pt}entails}\ {\isacharparenleft}{\kern0pt}\isaconst{sri{\isacharunderscore}{\kern0pt}host{\isachardot}{\kern0pt}sri{\isacharunderscore}{\kern0pt}derives}\ {\isacharbraceleft}{\kern0pt}{\isadigit{1}}{\isadigit{0}}{\isacharcomma}{\kern0pt}\ {\isadigit{1}}{\isadigit{1}}{\isacharbraceright}{\kern0pt}\ \isaconst{lvnAr}\ {\isacharparenleft}{\kern0pt}\isaconst{lvgAnte}\ \isavar{Rv}\ {\isacharparenleft}{\kern0pt}\isaconst{lvgKU}\ \isavar{Rv}{\isacharparenright}{\kern0pt}\ {\isacharparenleft}{\kern0pt}\isaconst{lvgKH}\ \isavar{Rv}{\isacharparenright}{\kern0pt}{\isacharparenright}{\kern0pt}\ {\isacharparenleft}{\kern0pt}\isaconst{sri{\isacharunderscore}{\kern0pt}tab{\isachardot}{\kern0pt}sgf{\isacharunderscore}{\kern0pt}gfix}\ {\isacharbraceleft}{\kern0pt}{\isadigit{1}}{\isadigit{0}}{\isacharcomma}{\kern0pt}\ {\isadigit{1}}{\isadigit{1}}{\isacharbraceright}{\kern0pt}\ \isaconst{lvnAr}{\isacharparenright}{\kern0pt}\ \isavar{bd}{\isacharparenright}{\kern0pt}\ \isavar{{\isasymTheta}}\ {\isacharparenleft}{\kern0pt}\isavar{x}\ \isactrlbold N{\isacharparenright}{\kern0pt}{\isacharsemicolon}{\kern0pt}\ \isaconst{prf{\isacharunderscore}{\kern0pt}derives{\isachardot}{\kern0pt}entails}\ {\isacharparenleft}{\kern0pt}\isaconst{sri{\isacharunderscore}{\kern0pt}host{\isachardot}{\kern0pt}sri{\isacharunderscore}{\kern0pt}derives}\ {\isacharbraceleft}{\kern0pt}{\isadigit{1}}{\isadigit{0}}{\isacharcomma}{\kern0pt}\ {\isadigit{1}}{\isadigit{1}}{\isacharbraceright}{\kern0pt}\ \isaconst{lvnAr}\ {\isacharparenleft}{\kern0pt}\isaconst{lvgAnte}\ \isavar{Rv}\ {\isacharparenleft}{\kern0pt}\isaconst{lvgKU}\ \isavar{Rv}{\isacharparenright}{\kern0pt}\ {\isacharparenleft}{\kern0pt}\isaconst{lvgKH}\ \isavar{Rv}{\isacharparenright}{\kern0pt}{\isacharparenright}{\kern0pt}\ {\isacharparenleft}{\kern0pt}\isaconst{sri{\isacharunderscore}{\kern0pt}tab{\isachardot}{\kern0pt}sgf{\isacharunderscore}{\kern0pt}gfix}\ {\isacharbraceleft}{\kern0pt}{\isadigit{1}}{\isadigit{0}}{\isacharcomma}{\kern0pt}\ {\isadigit{1}}{\isadigit{1}}{\isacharbraceright}{\kern0pt}\ \isaconst{lvnAr}{\isacharparenright}{\kern0pt}\ \isavar{bd}{\isacharparenright}{\kern0pt}\ \isavar{{\isasymTheta}}\ {\isacharparenleft}{\kern0pt}\isavar{Rv}\ \isactrlbold {\isasymcdot}\ \isavar{w}\ \isactrlbold {\isasymcdot}\ {\isacharparenleft}{\kern0pt}\isactrlbold n\isavar{a}{\isacharparenright}{\kern0pt}{\isacharparenright}{\kern0pt}{\isacharsemicolon}{\kern0pt}\ \isaconst{prf{\isacharunderscore}{\kern0pt}derives{\isachardot}{\kern0pt}entails}\ {\isacharparenleft}{\kern0pt}\isaconst{sri{\isacharunderscore}{\kern0pt}host{\isachardot}{\kern0pt}sri{\isacharunderscore}{\kern0pt}derives}\ {\isacharbraceleft}{\kern0pt}{\isadigit{1}}{\isadigit{0}}{\isacharcomma}{\kern0pt}\ {\isadigit{1}}{\isadigit{1}}{\isacharbraceright}{\kern0pt}\ \isaconst{lvnAr}\ {\isacharparenleft}{\kern0pt}\isaconst{lvgAnte}\ \isavar{Rv}\ {\isacharparenleft}{\kern0pt}\isaconst{lvgKU}\ \isavar{Rv}{\isacharparenright}{\kern0pt}\ {\isacharparenleft}{\kern0pt}\isaconst{lvgKH}\ \isavar{Rv}{\isacharparenright}{\kern0pt}{\isacharparenright}{\kern0pt}\ {\isacharparenleft}{\kern0pt}\isaconst{sri{\isacharunderscore}{\kern0pt}tab{\isachardot}{\kern0pt}sgf{\isacharunderscore}{\kern0pt}gfix}\ {\isacharbraceleft}{\kern0pt}{\isadigit{1}}{\isadigit{0}}{\isacharcomma}{\kern0pt}\ {\isadigit{1}}{\isadigit{1}}{\isacharbraceright}{\kern0pt}\ \isaconst{lvnAr}{\isacharparenright}{\kern0pt}\ \isavar{bd}{\isacharparenright}{\kern0pt}\ \isavar{{\isasymTheta}}\ {\isacharparenleft}{\kern0pt}\isaconst{sri{\isacharunderscore}{\kern0pt}acc}\ \isavar{Rv}\ \isactrlbold {\isasymcdot}\ \isavar{w}{\isacharparenright}{\kern0pt}{\isacharsemicolon}{\kern0pt}\ \isaconst{prf{\isacharunderscore}{\kern0pt}derives{\isachardot}{\kern0pt}entails}\ {\isacharparenleft}{\kern0pt}\isaconst{sri{\isacharunderscore}{\kern0pt}host{\isachardot}{\kern0pt}sri{\isacharunderscore}{\kern0pt}derives}\ {\isacharbraceleft}{\kern0pt}{\isadigit{1}}{\isadigit{0}}{\isacharcomma}{\kern0pt}\ {\isadigit{1}}{\isadigit{1}}{\isacharbraceright}{\kern0pt}\ \isaconst{lvnAr}\ {\isacharparenleft}{\kern0pt}\isaconst{lvgAnte}\ \isavar{Rv}\ {\isacharparenleft}{\kern0pt}\isaconst{lvgKU}\ \isavar{Rv}{\isacharparenright}{\kern0pt}\ {\isacharparenleft}{\kern0pt}\isaconst{lvgKH}\ \isavar{Rv}{\isacharparenright}{\kern0pt}{\isacharparenright}{\kern0pt}\ {\isacharparenleft}{\kern0pt}\isaconst{sri{\isacharunderscore}{\kern0pt}tab{\isachardot}{\kern0pt}sgf{\isacharunderscore}{\kern0pt}gfix}\ {\isacharbraceleft}{\kern0pt}{\isadigit{1}}{\isadigit{0}}{\isacharcomma}{\kern0pt}\ {\isadigit{1}}{\isadigit{1}}{\isacharbraceright}{\kern0pt}\ \isaconst{lvnAr}{\isacharparenright}{\kern0pt}\ \isavar{bd}{\isacharparenright}{\kern0pt}\ \isavar{{\isasymTheta}}\ {\isacharparenleft}{\kern0pt}\isaconst{lvgTO}\ \isavar{Rv}\ {\isacharparenleft}{\kern0pt}\isaconst{lvgKU}\ \isavar{Rv}{\isacharparenright}{\kern0pt}\ {\isacharparenleft}{\kern0pt}\isaconst{lvgKH}\ \isavar{Rv}{\isacharparenright}{\kern0pt}\ \isavar{w}\ \isactrlbold {\isasymcdot}\ \isavar{x}{\isacharparenright}{\kern0pt}{\isasymrbrakk}\ {\isasymLongrightarrow}\ \isaconst{prf{\isacharunderscore}{\kern0pt}derives{\isachardot}{\kern0pt}entails}\ {\isacharparenleft}{\kern0pt}\isaconst{sri{\isacharunderscore}{\kern0pt}host{\isachardot}{\kern0pt}sri{\isacharunderscore}{\kern0pt}derives}\ {\isacharbraceleft}{\kern0pt}{\isadigit{1}}{\isadigit{0}}{\isacharcomma}{\kern0pt}\ {\isadigit{1}}{\isadigit{1}}{\isacharbraceright}{\kern0pt}\ \isaconst{lvnAr}\ {\isacharparenleft}{\kern0pt}\isaconst{lvgAnte}\ \isavar{Rv}\ {\isacharparenleft}{\kern0pt}\isaconst{lvgKU}\ \isavar{Rv}{\isacharparenright}{\kern0pt}\ {\isacharparenleft}{\kern0pt}\isaconst{lvgKH}\ \isavar{Rv}{\isacharparenright}{\kern0pt}{\isacharparenright}{\kern0pt}\ {\isacharparenleft}{\kern0pt}\isaconst{sri{\isacharunderscore}{\kern0pt}tab{\isachardot}{\kern0pt}sgf{\isacharunderscore}{\kern0pt}gfix}\ {\isacharbraceleft}{\kern0pt}{\isadigit{1}}{\isadigit{0}}{\isacharcomma}{\kern0pt}\ {\isadigit{1}}{\isadigit{1}}{\isacharbraceright}{\kern0pt}\ \isaconst{lvnAr}{\isacharparenright}{\kern0pt}\ \isavar{bd}{\isacharparenright}{\kern0pt}\ \isavar{{\isasymTheta}}\ {\isacharparenleft}{\kern0pt}\isaconst{lvgTO}\ \isavar{Rv}\ {\isacharparenleft}{\kern0pt}\isaconst{lvgKU}\ \isavar{Rv}{\isacharparenright}{\kern0pt}\ {\isacharparenleft}{\kern0pt}\isaconst{lvgKH}\ \isavar{Rv}{\isacharparenright}{\kern0pt}\ \isavar{w}\ \isactrlbold {\isasymcdot}\ \isaconst{trP}\ \isactrlbold {\isadigit{0}}\ {\isacharparenleft}{\kern0pt}\isaconst{lvnAU}\ {\isacharparenleft}{\kern0pt}\isaconst{lvgKU}\ \isavar{Rv}{\isacharparenright}{\kern0pt}\ {\isacharbrackleft}{\kern0pt}\isavar{w}{\isacharcomma}{\kern0pt}\ \isavar{x}{\isacharbrackright}{\kern0pt}{\isacharparenright}{\kern0pt}\ {\isacharparenleft}{\kern0pt}\isactrlbold n\isaconst{Suc}\ {\isadigit{0}}{\isacharparenright}{\kern0pt}{\isacharparenright}{\kern0pt}}%
}%
\SNIP{SIGA-Paper-Statements:thm:lcl-Con0g+1-0}{%
\isakeywordONE{thm}\isamarkupfalse%
\ lcl{\isacharunderscore}{\kern0pt}Con{\isadigit{0}}g%
\isanewline%
}%
\SNIP{SIGA-Paper-Statements:thm:lcl-Con0g+1-1}{%
\isa{{\isasymlbrakk}\isaconst{lvg}\ \isavar{Rv}\ \isavar{Ltv}\ \isavar{Dv}{\isacharsemicolon}{\kern0pt}\ \isaconst{lvgAccLaw}\ \isavar{Rv}{\isasymrbrakk}\ {\isasymLongrightarrow}\ \isaconst{prf{\isacharunderscore}{\kern0pt}derives{\isachardot}{\kern0pt}entails}\ {\isacharparenleft}{\kern0pt}\isaconst{sri{\isacharunderscore}{\kern0pt}host{\isachardot}{\kern0pt}sri{\isacharunderscore}{\kern0pt}derives}\ {\isacharbraceleft}{\kern0pt}{\isadigit{1}}{\isadigit{0}}{\isacharcomma}{\kern0pt}\ {\isadigit{1}}{\isadigit{1}}{\isacharbraceright}{\kern0pt}\ \isaconst{lvnAr}\ {\isacharparenleft}{\kern0pt}\isaconst{lvgAnte}\ \isavar{Rv}\ {\isacharparenleft}{\kern0pt}\isaconst{lvgKU}\ \isavar{Rv}{\isacharparenright}{\kern0pt}\ {\isacharparenleft}{\kern0pt}\isaconst{lvgKH}\ \isavar{Rv}{\isacharparenright}{\kern0pt}{\isacharparenright}{\kern0pt}\ {\isacharparenleft}{\kern0pt}\isaconst{sri{\isacharunderscore}{\kern0pt}tab{\isachardot}{\kern0pt}sgf{\isacharunderscore}{\kern0pt}gfix}\ {\isacharbraceleft}{\kern0pt}{\isadigit{1}}{\isadigit{0}}{\isacharcomma}{\kern0pt}\ {\isadigit{1}}{\isadigit{1}}{\isacharbraceright}{\kern0pt}\ \isaconst{lvnAr}{\isacharparenright}{\kern0pt}\ {\isacharparenleft}{\kern0pt}{\isasymlambda}{\isacharunderscore}{\kern0pt}\ {\isacharunderscore}{\kern0pt}{\isachardot}{\kern0pt}\ {\isacharbrackleft}{\kern0pt}{\isacharbrackright}{\kern0pt}{\isacharparenright}{\kern0pt}{\isacharparenright}{\kern0pt}\ {\isasymemptyset}\ {\isacharparenleft}{\kern0pt}\isaconst{lvgCon}\ \isavar{Rv}\ \isavar{a}{\isacharparenright}{\kern0pt}}%
}%
\SNIP{SIGA-Paper-Statements:thm:lcl-COg+1-0}{%
\isakeywordONE{thm}\isamarkupfalse%
\ lcl{\isacharunderscore}{\kern0pt}COg%
\isanewline%
}%
\SNIP{SIGA-Paper-Statements:thm:lcl-COg+1-1}{%
\isa{{\isasymlbrakk}\isaconst{lvg}\ \isavar{Rv}\ \isavar{Ltv}\ \isavar{Dv}{\isacharsemicolon}{\kern0pt}\ \isaconst{lvgAccLaw}\ \isavar{Rv}{\isasymrbrakk}\ {\isasymLongrightarrow}\ \isaconst{c{\isadigit{3}}x{\isacharunderscore}{\kern0pt}trc{\isachardot}{\kern0pt}c{\isadigit{3}}x{\isacharunderscore}{\kern0pt}riCO}\ {\isacharbraceleft}{\kern0pt}{\isadigit{1}}{\isadigit{0}}{\isacharcomma}{\kern0pt}\ {\isadigit{1}}{\isadigit{1}}{\isacharbraceright}{\kern0pt}\ \isaconst{lvnAr}\ {\isacharparenleft}{\kern0pt}\isaconst{lvgAnte}\ \isavar{Rv}\ {\isacharparenleft}{\kern0pt}\isaconst{lvgKU}\ \isavar{Rv}{\isacharparenright}{\kern0pt}\ {\isacharparenleft}{\kern0pt}\isaconst{lvgKH}\ \isavar{Rv}{\isacharparenright}{\kern0pt}{\isacharparenright}{\kern0pt}\ {\isacharparenleft}{\kern0pt}{\isasymlambda}{\isacharunderscore}{\kern0pt}\ {\isacharunderscore}{\kern0pt}{\isachardot}{\kern0pt}\ {\isacharbrackleft}{\kern0pt}{\isacharbrackright}{\kern0pt}{\isacharparenright}{\kern0pt}\ {\isacharparenleft}{\kern0pt}\isaconst{c{\isadigit{3}}xPhi}\ {\isacharparenleft}{\kern0pt}\isaconst{lvgS}\ \isavar{Rv}\ {\isacharparenleft}{\kern0pt}\isaconst{lvgKU}\ \isavar{Rv}{\isacharparenright}{\kern0pt}\ {\isacharparenleft}{\kern0pt}\isaconst{lvgKH}\ \isavar{Rv}{\isacharparenright}{\kern0pt}\ {\isacharparenleft}{\kern0pt}\isactrlbold n\isavar{a}{\isacharparenright}{\kern0pt}\ {\isacharparenleft}{\kern0pt}\isactrlbold n\isavar{a}{\isacharparenright}{\kern0pt}{\isacharparenright}{\kern0pt}{\isacharparenright}{\kern0pt}\ {\isacharparenleft}{\kern0pt}\isaconst{lvgS}\ \isavar{Rv}\ {\isacharparenleft}{\kern0pt}\isaconst{lvgKU}\ \isavar{Rv}{\isacharparenright}{\kern0pt}\ {\isacharparenleft}{\kern0pt}\isaconst{lvgKH}\ \isavar{Rv}{\isacharparenright}{\kern0pt}\ {\isacharparenleft}{\kern0pt}\isactrlbold n\isavar{a}{\isacharparenright}{\kern0pt}\ {\isacharparenleft}{\kern0pt}\isactrlbold n\isavar{a}{\isacharparenright}{\kern0pt}{\isacharparenright}{\kern0pt}}%
}%
\SNIP{SIGA-Paper-Statements:thm:tcm-mem+1-0}{%
\isakeywordONE{thm}\isamarkupfalse%
\ tcm{\isacharunderscore}{\kern0pt}mem%
\isanewline%
}%
\SNIP{SIGA-Paper-Statements:thm:tcm-mem+1-1}{%
\isa{{\isasymlbrakk}\isaconst{lvg}\ \isavar{Rv}\ \isavar{Ltv}\ \isavar{Dv}{\isacharsemicolon}{\kern0pt}\ \isaconst{lvgAccLaw}\ \isavar{Rv}{\isacharsemicolon}{\kern0pt}\ \isaconst{wfcW}\ {\isacharparenleft}{\kern0pt}\isaconst{wftx}\ {\isacharbraceleft}{\kern0pt}{\isadigit{1}}{\isadigit{0}}{\isacharcomma}{\kern0pt}\ {\isadigit{1}}{\isadigit{1}}{\isacharbraceright}{\kern0pt}{\isacharparenright}{\kern0pt}\ \isavar{{\isasymGamma}}{\isacharsemicolon}{\kern0pt}\ \isaconst{wft}\ \isavar{u}{\isacharsemicolon}{\kern0pt}\ \isaconst{prf{\isacharunderscore}{\kern0pt}derives{\isachardot}{\kern0pt}entails}\ {\isacharparenleft}{\kern0pt}\isaconst{sri{\isacharunderscore}{\kern0pt}host{\isachardot}{\kern0pt}sri{\isacharunderscore}{\kern0pt}derives}\ {\isacharbraceleft}{\kern0pt}{\isadigit{1}}{\isadigit{0}}{\isacharcomma}{\kern0pt}\ {\isadigit{1}}{\isadigit{1}}{\isacharbraceright}{\kern0pt}\ \isaconst{lvnAr}\ {\isacharparenleft}{\kern0pt}\isaconst{lvgAnte}\ \isavar{Rv}\ {\isacharparenleft}{\kern0pt}\isaconst{lvgKU}\ \isavar{Rv}{\isacharparenright}{\kern0pt}\ {\isacharparenleft}{\kern0pt}\isaconst{lvgKH}\ \isavar{Rv}{\isacharparenright}{\kern0pt}{\isacharparenright}{\kern0pt}\ {\isacharparenleft}{\kern0pt}\isaconst{sri{\isacharunderscore}{\kern0pt}tab{\isachardot}{\kern0pt}sgf{\isacharunderscore}{\kern0pt}gfix}\ {\isacharbraceleft}{\kern0pt}{\isadigit{1}}{\isadigit{0}}{\isacharcomma}{\kern0pt}\ {\isadigit{1}}{\isadigit{1}}{\isacharbraceright}{\kern0pt}\ \isaconst{lvnAr}{\isacharparenright}{\kern0pt}\ {\isacharparenleft}{\kern0pt}{\isasymlambda}{\isacharunderscore}{\kern0pt}\ {\isacharunderscore}{\kern0pt}{\isachardot}{\kern0pt}\ {\isacharbrackleft}{\kern0pt}{\isacharbrackright}{\kern0pt}{\isacharparenright}{\kern0pt}{\isacharparenright}{\kern0pt}\ \isavar{{\isasymGamma}}\ {\isacharparenleft}{\kern0pt}\isavar{u}\ \isactrlbold N{\isacharparenright}{\kern0pt}{\isacharsemicolon}{\kern0pt}\ \isaconst{prf{\isacharunderscore}{\kern0pt}derives{\isachardot}{\kern0pt}entails}\ {\isacharparenleft}{\kern0pt}\isaconst{sri{\isacharunderscore}{\kern0pt}host{\isachardot}{\kern0pt}sri{\isacharunderscore}{\kern0pt}derives}\ {\isacharbraceleft}{\kern0pt}{\isadigit{1}}{\isadigit{0}}{\isacharcomma}{\kern0pt}\ {\isadigit{1}}{\isadigit{1}}{\isacharbraceright}{\kern0pt}\ \isaconst{lvnAr}\ {\isacharparenleft}{\kern0pt}\isaconst{lvgAnte}\ \isavar{Rv}\ {\isacharparenleft}{\kern0pt}\isaconst{lvgKU}\ \isavar{Rv}{\isacharparenright}{\kern0pt}\ {\isacharparenleft}{\kern0pt}\isaconst{lvgKH}\ \isavar{Rv}{\isacharparenright}{\kern0pt}{\isacharparenright}{\kern0pt}\ {\isacharparenleft}{\kern0pt}\isaconst{sri{\isacharunderscore}{\kern0pt}tab{\isachardot}{\kern0pt}sgf{\isacharunderscore}{\kern0pt}gfix}\ {\isacharbraceleft}{\kern0pt}{\isadigit{1}}{\isadigit{0}}{\isacharcomma}{\kern0pt}\ {\isadigit{1}}{\isadigit{1}}{\isacharbraceright}{\kern0pt}\ \isaconst{lvnAr}{\isacharparenright}{\kern0pt}\ {\isacharparenleft}{\kern0pt}{\isasymlambda}{\isacharunderscore}{\kern0pt}\ {\isacharunderscore}{\kern0pt}{\isachardot}{\kern0pt}\ {\isacharbrackleft}{\kern0pt}{\isacharbrackright}{\kern0pt}{\isacharparenright}{\kern0pt}{\isacharparenright}{\kern0pt}\ \isavar{{\isasymGamma}}\ {\isacharparenleft}{\kern0pt}\isavar{Rv}\ \isactrlbold {\isasymcdot}\ \isavar{u}\ \isactrlbold {\isasymcdot}\ {\isacharparenleft}{\kern0pt}\isactrlbold n\isavar{b}{\isacharparenright}{\kern0pt}{\isacharparenright}{\kern0pt}{\isasymrbrakk}\ {\isasymLongrightarrow}\ \isaconst{prf{\isacharunderscore}{\kern0pt}derives{\isachardot}{\kern0pt}entails}\ {\isacharparenleft}{\kern0pt}\isaconst{sri{\isacharunderscore}{\kern0pt}host{\isachardot}{\kern0pt}sri{\isacharunderscore}{\kern0pt}derives}\ {\isacharbraceleft}{\kern0pt}{\isadigit{1}}{\isadigit{0}}{\isacharcomma}{\kern0pt}\ {\isadigit{1}}{\isadigit{1}}{\isacharbraceright}{\kern0pt}\ \isaconst{lvnAr}\ {\isacharparenleft}{\kern0pt}\isaconst{lvgAnte}\ \isavar{Rv}\ {\isacharparenleft}{\kern0pt}\isaconst{lvgKU}\ \isavar{Rv}{\isacharparenright}{\kern0pt}\ {\isacharparenleft}{\kern0pt}\isaconst{lvgKH}\ \isavar{Rv}{\isacharparenright}{\kern0pt}{\isacharparenright}{\kern0pt}\ {\isacharparenleft}{\kern0pt}\isaconst{sri{\isacharunderscore}{\kern0pt}tab{\isachardot}{\kern0pt}sgf{\isacharunderscore}{\kern0pt}gfix}\ {\isacharbraceleft}{\kern0pt}{\isadigit{1}}{\isadigit{0}}{\isacharcomma}{\kern0pt}\ {\isadigit{1}}{\isadigit{1}}{\isacharbraceright}{\kern0pt}\ \isaconst{lvnAr}{\isacharparenright}{\kern0pt}\ {\isacharparenleft}{\kern0pt}{\isasymlambda}{\isacharunderscore}{\kern0pt}\ {\isacharunderscore}{\kern0pt}{\isachardot}{\kern0pt}\ {\isacharbrackleft}{\kern0pt}{\isacharbrackright}{\kern0pt}{\isacharparenright}{\kern0pt}{\isacharparenright}{\kern0pt}\ \isavar{{\isasymGamma}}\ {\isacharparenleft}{\kern0pt}\isaconst{lvgAnte}\ \isavar{Rv}\ {\isacharparenleft}{\kern0pt}\isaconst{lvgKU}\ \isavar{Rv}{\isacharparenright}{\kern0pt}\ {\isacharparenleft}{\kern0pt}\isaconst{lvgKH}\ \isavar{Rv}{\isacharparenright}{\kern0pt}\ {\isadigit{1}}{\isadigit{0}}\ {\isacharbrackleft}{\kern0pt}\isactrlbold n\isavar{b}{\isacharcomma}{\kern0pt}\ \isaconst{tc{\isadigit{0}}{\isacharunderscore}{\kern0pt}W}\ \isaconst{tc{\isadigit{0}}{\isacharunderscore}{\kern0pt}cS}\ {\isacharparenleft}{\kern0pt}\isaconst{tc{\isadigit{0}}{\isacharunderscore}{\kern0pt}tc}\ \isavar{u}\ \isaconst{tc{\isadigit{0}}{\isacharunderscore}{\kern0pt}cS}{\isacharparenright}{\kern0pt}{\isacharbrackright}{\kern0pt}{\isacharparenright}{\kern0pt}}%
}%
\SNIP{SIGA-Paper-Statements:context:rga+72-0}{%
\isakeywordONE{context}\isamarkupfalse%
\ rga%
}%
\SNIP{SIGA-Paper-Statements:thm:lcd-fin-lt-omR-0}{%
\isakeywordONE{thm}\isamarkupfalse%
\ lcd{\isacharunderscore}{\kern0pt}fin{\isacharunderscore}{\kern0pt}lt{\isacharunderscore}{\kern0pt}omR%
\isanewline%
}%
\SNIP{SIGA-Paper-Statements:thm:lcd-fin-lt-omR-1}{%
\isa{\isavar{{\isasymGamma}}\ {\isasymturnstile}\ \isaconst{sri{\isacharunderscore}{\kern0pt}cnfR}\ \isactrlbold {\isasymcdot}\ {\isacharparenleft}{\kern0pt}\isactrlbold n\isaconst{veb{\isacharunderscore}{\kern0pt}code}\ {\isacharparenleft}{\kern0pt}\isaconst{vfin}\ \isavar{n}{\isacharparenright}{\kern0pt}{\isacharparenright}{\kern0pt}\ \isactrlbold {\isasymcdot}\ {\isacharparenleft}{\kern0pt}\isactrlbold n\isaconst{veb{\isacharunderscore}{\kern0pt}code}\ {\isacharparenleft}{\kern0pt}\isaconst{VPhi}\ \isaconst{VZ}\ {\isacharparenleft}{\kern0pt}\isaconst{vfin}\ {\isadigit{1}}{\isacharparenright}{\kern0pt}\ \isaconst{VZ}{\isacharparenright}{\kern0pt}{\isacharparenright}{\kern0pt}}%
}%
\SNIP{SIGA-Paper-Statements:thm:lcd-om-lt-om1R-0}{%
\isakeywordONE{thm}\isamarkupfalse%
\ lcd{\isacharunderscore}{\kern0pt}om{\isacharunderscore}{\kern0pt}lt{\isacharunderscore}{\kern0pt}om{\isadigit{1}}R%
\isanewline%
}%
\SNIP{SIGA-Paper-Statements:thm:lcd-om-lt-om1R-1}{%
\isa{\isavar{{\isasymGamma}}\ {\isasymturnstile}\ \isaconst{sri{\isacharunderscore}{\kern0pt}cnfR}\ \isactrlbold {\isasymcdot}\ {\isacharparenleft}{\kern0pt}\isactrlbold n\isaconst{veb{\isacharunderscore}{\kern0pt}code}\ {\isacharparenleft}{\kern0pt}\isaconst{VPhi}\ \isaconst{VZ}\ {\isacharparenleft}{\kern0pt}\isaconst{vfin}\ {\isadigit{1}}{\isacharparenright}{\kern0pt}\ \isaconst{VZ}{\isacharparenright}{\kern0pt}{\isacharparenright}{\kern0pt}\ \isactrlbold {\isasymcdot}\ {\isacharparenleft}{\kern0pt}\isactrlbold n\isaconst{veb{\isacharunderscore}{\kern0pt}code}\ {\isacharparenleft}{\kern0pt}\isaconst{VPhi}\ \isaconst{VZ}\ {\isacharparenleft}{\kern0pt}\isaconst{vfin}\ {\isadigit{1}}{\isacharparenright}{\kern0pt}\ {\isacharparenleft}{\kern0pt}\isaconst{vfin}\ {\isadigit{1}}{\isacharparenright}{\kern0pt}{\isacharparenright}{\kern0pt}{\isacharparenright}{\kern0pt}}%
}%
\SNIP{SIGA-Paper-Statements:thm:tc0-cS-pt-0}{%
\isakeywordONE{thm}\isamarkupfalse%
\ tc{\isadigit{0}}{\isacharunderscore}{\kern0pt}cS{\isacharunderscore}{\kern0pt}pt%
\isanewline%
}%
\SNIP{SIGA-Paper-Statements:thm:tc0-cS-pt-1}{%
\isa{\isavar{{\isasymGamma}}\ {\isasymturnstile}\ \isavar{y}\ \isactrlbold N\ {\isasymLongrightarrow}\ \isavar{{\isasymGamma}}\ {\isasymturnstile}\ \isaconst{tc{\isadigit{0}}{\isacharunderscore}{\kern0pt}W}\ \isaconst{tc{\isadigit{0}}{\isacharunderscore}{\kern0pt}cS}\ \isavar{y}\ \isactrlbold {\isacharequal}{\kern0pt}\ \isaconst{trP}\ \isactrlbold {\isadigit{0}}\ {\isacharparenleft}{\kern0pt}\isaconst{mkAppS}\ {\isacharparenleft}{\kern0pt}\isactrlbold n{\isasymlbrace}\isaconst{trmGfix}\ \isaconst{tc{\isadigit{0}}{\isacharunderscore}{\kern0pt}Phi{\isadigit{0}}}{\isasymrbrace}{\isacharparenright}{\kern0pt}\ {\isacharparenleft}{\kern0pt}\isaconst{trNumC}\ \isavar{y}{\isacharparenright}{\kern0pt}{\isacharparenright}{\kern0pt}\ {\isacharparenleft}{\kern0pt}\isactrlbold n\isaconst{Suc}\ {\isadigit{0}}{\isacharparenright}{\kern0pt}}%
}%
\SNIP{SIGA-Paper-Statements:thm:tc0-bot-def-0}{%
\isakeywordONE{thm}\isamarkupfalse%
\ tc{\isadigit{0}}{\isacharunderscore}{\kern0pt}bot{\isacharunderscore}{\kern0pt}def%
\isanewline%
}%
\SNIP{SIGA-Paper-Statements:thm:tc0-bot-def-1}{%
\isa{\isaconst{tc{\isadigit{0}}{\isacharunderscore}{\kern0pt}bot}\ {\isasymequiv}\ \isactrlbold {\isadigit{0}}\ \isactrlbold {\isacharequal}{\kern0pt}\ \isactrlbold S\ \isactrlbold {\isadigit{0}}}%
}%
\SNIP{SIGA-Paper-Statements:thm:tc0-M-def-0}{%
\isakeywordONE{thm}\isamarkupfalse%
\ tc{\isadigit{0}}{\isacharunderscore}{\kern0pt}M{\isacharunderscore}{\kern0pt}def%
\isanewline%
}%
\SNIP{SIGA-Paper-Statements:thm:tc0-M-def-1}{%
\isa{\isaconst{tc{\isadigit{0}}{\isacharunderscore}{\kern0pt}M}\ {\isasymequiv}\ \isactrlbold {\isasymnot}\isactrlbold v\isactrlsub {\isadigit{0}}\ \isactrlbold {\isacharequal}{\kern0pt}\ \isaconst{tc{\isadigit{0}}{\isacharunderscore}{\kern0pt}W}\ {\isacharparenleft}{\kern0pt}\isaconst{trmVar}\ {\isadigit{2}}{\isacharparenright}{\kern0pt}\ {\isacharparenleft}{\kern0pt}\isaconst{trmVar}\ {\isadigit{1}}{\isacharparenright}{\kern0pt}\ \isactrlbold {\isasymor}\ \isaconst{sri{\isacharunderscore}{\kern0pt}tab{\isachardot}{\kern0pt}sri{\isacharunderscore}{\kern0pt}F}\ {\isadigit{1}}{\isadigit{0}}\ {\isacharbrackleft}{\kern0pt}\isaconst{trmVar}\ {\isadigit{3}}{\isacharcomma}{\kern0pt}\ \isactrlbold v\isactrlsub {\isadigit{0}}{\isacharbrackright}{\kern0pt}\ {\isacharparenleft}{\kern0pt}\isaconst{trmVar}\ {\isadigit{5}}\ \isactrlbold {\isasymcdot}\ \isaconst{trmVar}\ {\isadigit{1}}{\isacharparenright}{\kern0pt}}%
}%
\SNIP{SIGA-Paper-Statements:thm:tc0-B-def-0}{%
\isakeywordONE{thm}\isamarkupfalse%
\ tc{\isadigit{0}}{\isacharunderscore}{\kern0pt}B{\isacharunderscore}{\kern0pt}def%
\isanewline%
}%
\SNIP{SIGA-Paper-Statements:thm:tc0-B-def-1}{%
\isa{\isaconst{tc{\isadigit{0}}{\isacharunderscore}{\kern0pt}B}\ {\isasymequiv}\ \isaconst{trmVar}\ {\isadigit{2}}\ \isactrlbold {\isacharequal}{\kern0pt}\ \isaconst{tc{\isadigit{0}}{\isacharunderscore}{\kern0pt}tc}\ {\isacharparenleft}{\kern0pt}\isaconst{trmVar}\ {\isadigit{1}}{\isacharparenright}{\kern0pt}\ \isactrlbold v\isactrlsub {\isadigit{0}}\ \isactrlbold {\isasymand}\ \isaconst{allq}\ {\isacharparenleft}{\kern0pt}\isaconst{allq}\ \isaconst{tc{\isadigit{0}}{\isacharunderscore}{\kern0pt}M}{\isacharparenright}{\kern0pt}}%
}%
\SNIP{SIGA-Paper-Statements:thm:tc0-Phi0-def-0}{%
\isakeywordONE{thm}\isamarkupfalse%
\ tc{\isadigit{0}}{\isacharunderscore}{\kern0pt}Phi{\isadigit{0}}{\isacharunderscore}{\kern0pt}def%
\isanewline%
}%
\SNIP{SIGA-Paper-Statements:thm:tc0-Phi0-def-1}{%
\isa{\isaconst{tc{\isadigit{0}}{\isacharunderscore}{\kern0pt}Phi{\isadigit{0}}}\ {\isasymequiv}\ \isactrlbold v\isactrlsub {\isadigit{0}}\ \isactrlbold {\isacharequal}{\kern0pt}\ \isactrlbold {\isadigit{0}}\ \isactrlbold {\isasymor}\ \isaconst{exq}\ {\isacharparenleft}{\kern0pt}\isaconst{exq}\ \isaconst{tc{\isadigit{0}}{\isacharunderscore}{\kern0pt}B}{\isacharparenright}{\kern0pt}}%
}%
\SNIP{SIGA-Paper-Statements:thm:tc0-Set-def-0}{%
\isakeywordONE{thm}\isamarkupfalse%
\ tc{\isadigit{0}}{\isacharunderscore}{\kern0pt}Set{\isacharunderscore}{\kern0pt}def%
\isanewline%
}%
\SNIP{SIGA-Paper-Statements:thm:tc0-Set-def-1}{%
\isa{\isaconst{tc{\isadigit{0}}{\isacharunderscore}{\kern0pt}Set}\ \isavar{x}\ {\isasymequiv}\ \isaconst{sgf{\isacharunderscore}{\kern0pt}Gfix}\ \isaconst{tc{\isadigit{0}}{\isacharunderscore}{\kern0pt}Phi{\isadigit{0}}}\ \isactrlbold {\isasymcdot}\ \isavar{x}}%
}%
\SNIP{SIGA-Paper-Statements:thm:tc0-y2-def-0}{%
\isakeywordONE{thm}\isamarkupfalse%
\ tc{\isadigit{0}}{\isacharunderscore}{\kern0pt}y{\isadigit{2}}{\isacharunderscore}{\kern0pt}def%
\isanewline%
}%
\SNIP{SIGA-Paper-Statements:thm:tc0-y2-def-1}{%
\isa{\isaconst{tc{\isadigit{0}}{\isacharunderscore}{\kern0pt}y{\isadigit{2}}}\ {\isasymequiv}\ \isaconst{cpPair}\ {\isacharparenleft}{\kern0pt}\isactrlbold n\isaconst{Suc}\ {\isacharparenleft}{\kern0pt}\isaconst{Suc}\ {\isadigit{0}}{\isacharparenright}{\kern0pt}{\isacharparenright}{\kern0pt}\ \isactrlbold {\isadigit{0}}}%
}%
\SNIP{SIGA-Paper-Statements:context:lvg0+4-0}{%
\isakeywordONE{context}\isamarkupfalse%
\ lvg{\isadigit{0}}%
}%
\SNIP{SIGA-Paper-Statements:thm:lvp-RIiOg-0}{%
\isakeywordONE{thm}\isamarkupfalse%
\ lvp{\isacharunderscore}{\kern0pt}RIiOg%
\isanewline%
}%
\SNIP{SIGA-Paper-Statements:thm:lvp-RIiOg-1}{%
\isa{{\isasymlbrakk}\isaconst{wft}\ \isavar{u}{\isacharsemicolon}{\kern0pt}\ \isaconst{wft}\ \isavar{C}{\isacharsemicolon}{\kern0pt}\ \isaconst{prf{\isacharunderscore}{\kern0pt}derives{\isachardot}{\kern0pt}entails}\ {\isacharparenleft}{\kern0pt}\isaconst{sri{\isacharunderscore}{\kern0pt}host{\isachardot}{\kern0pt}sri{\isacharunderscore}{\kern0pt}derives}\ {\isacharbraceleft}{\kern0pt}{\isadigit{1}}{\isadigit{0}}{\isacharcomma}{\kern0pt}\ {\isadigit{1}}{\isadigit{1}}{\isacharbraceright}{\kern0pt}\ \isaconst{lvnAr}\ {\isacharparenleft}{\kern0pt}\isaconst{lvgAnte}\ \isafree{Rv}\ {\isacharparenleft}{\kern0pt}\isaconst{lvgKU}\ \isafree{Rv}{\isacharparenright}{\kern0pt}\ {\isacharparenleft}{\kern0pt}\isaconst{lvgKH}\ \isafree{Rv}{\isacharparenright}{\kern0pt}{\isacharparenright}{\kern0pt}\ {\isacharparenleft}{\kern0pt}\isaconst{sri{\isacharunderscore}{\kern0pt}tab{\isachardot}{\kern0pt}sgf{\isacharunderscore}{\kern0pt}gfix}\ {\isacharbraceleft}{\kern0pt}{\isadigit{1}}{\isadigit{0}}{\isacharcomma}{\kern0pt}\ {\isadigit{1}}{\isadigit{1}}{\isacharbraceright}{\kern0pt}\ \isaconst{lvnAr}{\isacharparenright}{\kern0pt}\ {\isacharparenleft}{\kern0pt}{\isasymlambda}{\isacharunderscore}{\kern0pt}\ {\isacharunderscore}{\kern0pt}{\isachardot}{\kern0pt}\ {\isacharbrackleft}{\kern0pt}{\isacharbrackright}{\kern0pt}{\isacharparenright}{\kern0pt}{\isacharparenright}{\kern0pt}\ \isavar{{\isasymDelta}}\ {\isacharparenleft}{\kern0pt}\isavar{C}\ \isactrlbold N{\isacharparenright}{\kern0pt}{\isacharsemicolon}{\kern0pt}\ \isaconst{wfcW}\ {\isacharparenleft}{\kern0pt}\isaconst{wftx}\ {\isacharbraceleft}{\kern0pt}{\isadigit{1}}{\isadigit{0}}{\isacharcomma}{\kern0pt}\ {\isadigit{1}}{\isadigit{1}}{\isacharbraceright}{\kern0pt}{\isacharparenright}{\kern0pt}\ \isavar{{\isasymDelta}}{\isacharsemicolon}{\kern0pt}\ \isaconst{wft}\ \isavar{w}{\isacharsemicolon}{\kern0pt}\ \isaconst{wft}\ \isavar{x}{\isacharsemicolon}{\kern0pt}\ \isaconst{wft}\ \isavar{y}{\isacharsemicolon}{\kern0pt}\ \isaconst{prf{\isacharunderscore}{\kern0pt}derives{\isachardot}{\kern0pt}entails}\ {\isacharparenleft}{\kern0pt}\isaconst{sri{\isacharunderscore}{\kern0pt}host{\isachardot}{\kern0pt}sri{\isacharunderscore}{\kern0pt}derives}\ {\isacharbraceleft}{\kern0pt}{\isadigit{1}}{\isadigit{0}}{\isacharcomma}{\kern0pt}\ {\isadigit{1}}{\isadigit{1}}{\isacharbraceright}{\kern0pt}\ \isaconst{lvnAr}\ {\isacharparenleft}{\kern0pt}\isaconst{lvgAnte}\ \isafree{Rv}\ {\isacharparenleft}{\kern0pt}\isaconst{lvgKU}\ \isafree{Rv}{\isacharparenright}{\kern0pt}\ {\isacharparenleft}{\kern0pt}\isaconst{lvgKH}\ \isafree{Rv}{\isacharparenright}{\kern0pt}{\isacharparenright}{\kern0pt}\ {\isacharparenleft}{\kern0pt}\isaconst{sri{\isacharunderscore}{\kern0pt}tab{\isachardot}{\kern0pt}sgf{\isacharunderscore}{\kern0pt}gfix}\ {\isacharbraceleft}{\kern0pt}{\isadigit{1}}{\isadigit{0}}{\isacharcomma}{\kern0pt}\ {\isadigit{1}}{\isadigit{1}}{\isacharbraceright}{\kern0pt}\ \isaconst{lvnAr}{\isacharparenright}{\kern0pt}\ {\isacharparenleft}{\kern0pt}{\isasymlambda}{\isacharunderscore}{\kern0pt}\ {\isacharunderscore}{\kern0pt}{\isachardot}{\kern0pt}\ {\isacharbrackleft}{\kern0pt}{\isacharbrackright}{\kern0pt}{\isacharparenright}{\kern0pt}{\isacharparenright}{\kern0pt}\ \isavar{{\isasymDelta}}\ {\isacharparenleft}{\kern0pt}\isavar{w}\ \isactrlbold N{\isacharparenright}{\kern0pt}{\isacharsemicolon}{\kern0pt}\ \isaconst{prf{\isacharunderscore}{\kern0pt}derives{\isachardot}{\kern0pt}entails}\ {\isacharparenleft}{\kern0pt}\isaconst{sri{\isacharunderscore}{\kern0pt}host{\isachardot}{\kern0pt}sri{\isacharunderscore}{\kern0pt}derives}\ {\isacharbraceleft}{\kern0pt}{\isadigit{1}}{\isadigit{0}}{\isacharcomma}{\kern0pt}\ {\isadigit{1}}{\isadigit{1}}{\isacharbraceright}{\kern0pt}\ \isaconst{lvnAr}\ {\isacharparenleft}{\kern0pt}\isaconst{lvgAnte}\ \isafree{Rv}\ {\isacharparenleft}{\kern0pt}\isaconst{lvgKU}\ \isafree{Rv}{\isacharparenright}{\kern0pt}\ {\isacharparenleft}{\kern0pt}\isaconst{lvgKH}\ \isafree{Rv}{\isacharparenright}{\kern0pt}{\isacharparenright}{\kern0pt}\ {\isacharparenleft}{\kern0pt}\isaconst{sri{\isacharunderscore}{\kern0pt}tab{\isachardot}{\kern0pt}sgf{\isacharunderscore}{\kern0pt}gfix}\ {\isacharbraceleft}{\kern0pt}{\isadigit{1}}{\isadigit{0}}{\isacharcomma}{\kern0pt}\ {\isadigit{1}}{\isadigit{1}}{\isacharbraceright}{\kern0pt}\ \isaconst{lvnAr}{\isacharparenright}{\kern0pt}\ {\isacharparenleft}{\kern0pt}{\isasymlambda}{\isacharunderscore}{\kern0pt}\ {\isacharunderscore}{\kern0pt}{\isachardot}{\kern0pt}\ {\isacharbrackleft}{\kern0pt}{\isacharbrackright}{\kern0pt}{\isacharparenright}{\kern0pt}{\isacharparenright}{\kern0pt}\ \isavar{{\isasymDelta}}\ {\isacharparenleft}{\kern0pt}\isavar{x}\ \isactrlbold N{\isacharparenright}{\kern0pt}{\isacharsemicolon}{\kern0pt}\ \isaconst{prf{\isacharunderscore}{\kern0pt}derives{\isachardot}{\kern0pt}entails}\ {\isacharparenleft}{\kern0pt}\isaconst{sri{\isacharunderscore}{\kern0pt}host{\isachardot}{\kern0pt}sri{\isacharunderscore}{\kern0pt}derives}\ {\isacharbraceleft}{\kern0pt}{\isadigit{1}}{\isadigit{0}}{\isacharcomma}{\kern0pt}\ {\isadigit{1}}{\isadigit{1}}{\isacharbraceright}{\kern0pt}\ \isaconst{lvnAr}\ {\isacharparenleft}{\kern0pt}\isaconst{lvgAnte}\ \isafree{Rv}\ {\isacharparenleft}{\kern0pt}\isaconst{lvgKU}\ \isafree{Rv}{\isacharparenright}{\kern0pt}\ {\isacharparenleft}{\kern0pt}\isaconst{lvgKH}\ \isafree{Rv}{\isacharparenright}{\kern0pt}{\isacharparenright}{\kern0pt}\ {\isacharparenleft}{\kern0pt}\isaconst{sri{\isacharunderscore}{\kern0pt}tab{\isachardot}{\kern0pt}sgf{\isacharunderscore}{\kern0pt}gfix}\ {\isacharbraceleft}{\kern0pt}{\isadigit{1}}{\isadigit{0}}{\isacharcomma}{\kern0pt}\ {\isadigit{1}}{\isadigit{1}}{\isacharbraceright}{\kern0pt}\ \isaconst{lvnAr}{\isacharparenright}{\kern0pt}\ {\isacharparenleft}{\kern0pt}{\isasymlambda}{\isacharunderscore}{\kern0pt}\ {\isacharunderscore}{\kern0pt}{\isachardot}{\kern0pt}\ {\isacharbrackleft}{\kern0pt}{\isacharbrackright}{\kern0pt}{\isacharparenright}{\kern0pt}{\isacharparenright}{\kern0pt}\ \isavar{{\isasymDelta}}\ {\isacharparenleft}{\kern0pt}\isavar{y}\ \isactrlbold N{\isacharparenright}{\kern0pt}{\isacharsemicolon}{\kern0pt}\ \isaconst{prf{\isacharunderscore}{\kern0pt}derives{\isachardot}{\kern0pt}entails}\ {\isacharparenleft}{\kern0pt}\isaconst{sri{\isacharunderscore}{\kern0pt}host{\isachardot}{\kern0pt}sri{\isacharunderscore}{\kern0pt}derives}\ {\isacharbraceleft}{\kern0pt}{\isadigit{1}}{\isadigit{0}}{\isacharcomma}{\kern0pt}\ {\isadigit{1}}{\isadigit{1}}{\isacharbraceright}{\kern0pt}\ \isaconst{lvnAr}\ {\isacharparenleft}{\kern0pt}\isaconst{lvgAnte}\ \isafree{Rv}\ {\isacharparenleft}{\kern0pt}\isaconst{lvgKU}\ \isafree{Rv}{\isacharparenright}{\kern0pt}\ {\isacharparenleft}{\kern0pt}\isaconst{lvgKH}\ \isafree{Rv}{\isacharparenright}{\kern0pt}{\isacharparenright}{\kern0pt}\ {\isacharparenleft}{\kern0pt}\isaconst{sri{\isacharunderscore}{\kern0pt}tab{\isachardot}{\kern0pt}sgf{\isacharunderscore}{\kern0pt}gfix}\ {\isacharbraceleft}{\kern0pt}{\isadigit{1}}{\isadigit{0}}{\isacharcomma}{\kern0pt}\ {\isadigit{1}}{\isadigit{1}}{\isacharbraceright}{\kern0pt}\ \isaconst{lvnAr}{\isacharparenright}{\kern0pt}\ {\isacharparenleft}{\kern0pt}{\isasymlambda}{\isacharunderscore}{\kern0pt}\ {\isacharunderscore}{\kern0pt}{\isachardot}{\kern0pt}\ {\isacharbrackleft}{\kern0pt}{\isacharbrackright}{\kern0pt}{\isacharparenright}{\kern0pt}{\isacharparenright}{\kern0pt}\ \isavar{{\isasymDelta}}\ {\isacharparenleft}{\kern0pt}\isafree{Rv}\ \isactrlbold {\isasymcdot}\ \isavar{w}\ \isactrlbold {\isasymcdot}\ \isavar{u}{\isacharparenright}{\kern0pt}{\isacharsemicolon}{\kern0pt}\ \isaconst{prf{\isacharunderscore}{\kern0pt}derives{\isachardot}{\kern0pt}entails}\ {\isacharparenleft}{\kern0pt}\isaconst{sri{\isacharunderscore}{\kern0pt}host{\isachardot}{\kern0pt}sri{\isacharunderscore}{\kern0pt}derives}\ {\isacharbraceleft}{\kern0pt}{\isadigit{1}}{\isadigit{0}}{\isacharcomma}{\kern0pt}\ {\isadigit{1}}{\isadigit{1}}{\isacharbraceright}{\kern0pt}\ \isaconst{lvnAr}\ {\isacharparenleft}{\kern0pt}\isaconst{lvgAnte}\ \isafree{Rv}\ {\isacharparenleft}{\kern0pt}\isaconst{lvgKU}\ \isafree{Rv}{\isacharparenright}{\kern0pt}\ {\isacharparenleft}{\kern0pt}\isaconst{lvgKH}\ \isafree{Rv}{\isacharparenright}{\kern0pt}{\isacharparenright}{\kern0pt}\ {\isacharparenleft}{\kern0pt}\isaconst{sri{\isacharunderscore}{\kern0pt}tab{\isachardot}{\kern0pt}sgf{\isacharunderscore}{\kern0pt}gfix}\ {\isacharbraceleft}{\kern0pt}{\isadigit{1}}{\isadigit{0}}{\isacharcomma}{\kern0pt}\ {\isadigit{1}}{\isadigit{1}}{\isacharbraceright}{\kern0pt}\ \isaconst{lvnAr}{\isacharparenright}{\kern0pt}\ {\isacharparenleft}{\kern0pt}{\isasymlambda}{\isacharunderscore}{\kern0pt}\ {\isacharunderscore}{\kern0pt}{\isachardot}{\kern0pt}\ {\isacharbrackleft}{\kern0pt}{\isacharbrackright}{\kern0pt}{\isacharparenright}{\kern0pt}{\isacharparenright}{\kern0pt}\ \isavar{{\isasymDelta}}\ {\isacharparenleft}{\kern0pt}\isaconst{c{\isadigit{3}}xF}\ {\isadigit{1}}{\isadigit{0}}\ {\isacharbrackleft}{\kern0pt}\isavar{w}{\isacharcomma}{\kern0pt}\ \isavar{x}{\isacharbrackright}{\kern0pt}\ {\isacharparenleft}{\kern0pt}\isavar{Q}\ \isactrlbold {\isasymcdot}\ \isavar{y}{\isacharparenright}{\kern0pt}{\isacharparenright}{\kern0pt}{\isacharsemicolon}{\kern0pt}\ {\isasymAnd}\isabound{{\isasymTheta}}{\isachardot}{\kern0pt}\ {\isasymlbrakk}\isaconst{wfcW}\ {\isacharparenleft}{\kern0pt}\isaconst{wftx}\ {\isacharbraceleft}{\kern0pt}{\isadigit{1}}{\isadigit{0}}{\isacharcomma}{\kern0pt}\ {\isadigit{1}}{\isadigit{1}}{\isacharbraceright}{\kern0pt}{\isacharparenright}{\kern0pt}\ \isabound{{\isasymTheta}}{\isacharsemicolon}{\kern0pt}\ {\isasymAnd}\isabound{{\isasymphi}}{\isachardot}{\kern0pt}\ \isaconst{prf{\isacharunderscore}{\kern0pt}derives{\isachardot}{\kern0pt}entails}\ {\isacharparenleft}{\kern0pt}\isaconst{sri{\isacharunderscore}{\kern0pt}host{\isachardot}{\kern0pt}sri{\isacharunderscore}{\kern0pt}derives}\ {\isacharbraceleft}{\kern0pt}{\isadigit{1}}{\isadigit{0}}{\isacharcomma}{\kern0pt}\ {\isadigit{1}}{\isadigit{1}}{\isacharbraceright}{\kern0pt}\ \isaconst{lvnAr}\ {\isacharparenleft}{\kern0pt}\isaconst{lvgAnte}\ \isafree{Rv}\ {\isacharparenleft}{\kern0pt}\isaconst{lvgKU}\ \isafree{Rv}{\isacharparenright}{\kern0pt}\ {\isacharparenleft}{\kern0pt}\isaconst{lvgKH}\ \isafree{Rv}{\isacharparenright}{\kern0pt}{\isacharparenright}{\kern0pt}\ {\isacharparenleft}{\kern0pt}\isaconst{sri{\isacharunderscore}{\kern0pt}tab{\isachardot}{\kern0pt}sgf{\isacharunderscore}{\kern0pt}gfix}\ {\isacharbraceleft}{\kern0pt}{\isadigit{1}}{\isadigit{0}}{\isacharcomma}{\kern0pt}\ {\isadigit{1}}{\isadigit{1}}{\isacharbraceright}{\kern0pt}\ \isaconst{lvnAr}{\isacharparenright}{\kern0pt}\ {\isacharparenleft}{\kern0pt}{\isasymlambda}{\isacharunderscore}{\kern0pt}\ {\isacharunderscore}{\kern0pt}{\isachardot}{\kern0pt}\ {\isacharbrackleft}{\kern0pt}{\isacharbrackright}{\kern0pt}{\isacharparenright}{\kern0pt}{\isacharparenright}{\kern0pt}\ \isavar{{\isasymDelta}}\ \isabound{{\isasymphi}}\ {\isasymLongrightarrow}\ \isaconst{prf{\isacharunderscore}{\kern0pt}derives{\isachardot}{\kern0pt}entails}\ {\isacharparenleft}{\kern0pt}\isaconst{sri{\isacharunderscore}{\kern0pt}host{\isachardot}{\kern0pt}sri{\isacharunderscore}{\kern0pt}derives}\ {\isacharbraceleft}{\kern0pt}{\isadigit{1}}{\isadigit{0}}{\isacharcomma}{\kern0pt}\ {\isadigit{1}}{\isadigit{1}}{\isacharbraceright}{\kern0pt}\ \isaconst{lvnAr}\ {\isacharparenleft}{\kern0pt}\isaconst{lvgAnte}\ \isafree{Rv}\ {\isacharparenleft}{\kern0pt}\isaconst{lvgKU}\ \isafree{Rv}{\isacharparenright}{\kern0pt}\ {\isacharparenleft}{\kern0pt}\isaconst{lvgKH}\ \isafree{Rv}{\isacharparenright}{\kern0pt}{\isacharparenright}{\kern0pt}\ {\isacharparenleft}{\kern0pt}\isaconst{sri{\isacharunderscore}{\kern0pt}tab{\isachardot}{\kern0pt}sgf{\isacharunderscore}{\kern0pt}gfix}\ {\isacharbraceleft}{\kern0pt}{\isadigit{1}}{\isadigit{0}}{\isacharcomma}{\kern0pt}\ {\isadigit{1}}{\isadigit{1}}{\isacharbraceright}{\kern0pt}\ \isaconst{lvnAr}{\isacharparenright}{\kern0pt}\ {\isacharparenleft}{\kern0pt}{\isasymlambda}{\isacharunderscore}{\kern0pt}\ {\isacharunderscore}{\kern0pt}{\isachardot}{\kern0pt}\ {\isacharbrackleft}{\kern0pt}{\isacharbrackright}{\kern0pt}{\isacharparenright}{\kern0pt}{\isacharparenright}{\kern0pt}\ \isabound{{\isasymTheta}}\ \isabound{{\isasymphi}}{\isacharsemicolon}{\kern0pt}\ \isaconst{prf{\isacharunderscore}{\kern0pt}derives{\isachardot}{\kern0pt}entails}\ {\isacharparenleft}{\kern0pt}\isaconst{sri{\isacharunderscore}{\kern0pt}host{\isachardot}{\kern0pt}sri{\isacharunderscore}{\kern0pt}derives}\ {\isacharbraceleft}{\kern0pt}{\isadigit{1}}{\isadigit{0}}{\isacharcomma}{\kern0pt}\ {\isadigit{1}}{\isadigit{1}}{\isacharbraceright}{\kern0pt}\ \isaconst{lvnAr}\ {\isacharparenleft}{\kern0pt}\isaconst{lvgAnte}\ \isafree{Rv}\ {\isacharparenleft}{\kern0pt}\isaconst{lvgKU}\ \isafree{Rv}{\isacharparenright}{\kern0pt}\ {\isacharparenleft}{\kern0pt}\isaconst{lvgKH}\ \isafree{Rv}{\isacharparenright}{\kern0pt}{\isacharparenright}{\kern0pt}\ {\isacharparenleft}{\kern0pt}\isaconst{sri{\isacharunderscore}{\kern0pt}tab{\isachardot}{\kern0pt}sgf{\isacharunderscore}{\kern0pt}gfix}\ {\isacharbraceleft}{\kern0pt}{\isadigit{1}}{\isadigit{0}}{\isacharcomma}{\kern0pt}\ {\isadigit{1}}{\isadigit{1}}{\isacharbraceright}{\kern0pt}\ \isaconst{lvnAr}{\isacharparenright}{\kern0pt}\ {\isacharparenleft}{\kern0pt}{\isasymlambda}{\isacharunderscore}{\kern0pt}\ {\isacharunderscore}{\kern0pt}{\isachardot}{\kern0pt}\ {\isacharbrackleft}{\kern0pt}{\isacharbrackright}{\kern0pt}{\isacharparenright}{\kern0pt}{\isacharparenright}{\kern0pt}\ \isabound{{\isasymTheta}}\ {\isacharparenleft}{\kern0pt}\isavar{Q}\ \isactrlbold {\isasymcdot}\ \isavar{y}{\isacharparenright}{\kern0pt}{\isasymrbrakk}\ {\isasymLongrightarrow}\ \isaconst{prf{\isacharunderscore}{\kern0pt}derives{\isachardot}{\kern0pt}entails}\ {\isacharparenleft}{\kern0pt}\isaconst{sri{\isacharunderscore}{\kern0pt}host{\isachardot}{\kern0pt}sri{\isacharunderscore}{\kern0pt}derives}\ {\isacharbraceleft}{\kern0pt}{\isadigit{1}}{\isadigit{0}}{\isacharcomma}{\kern0pt}\ {\isadigit{1}}{\isadigit{1}}{\isacharbraceright}{\kern0pt}\ \isaconst{lvnAr}\ {\isacharparenleft}{\kern0pt}\isaconst{lvgAnte}\ \isafree{Rv}\ {\isacharparenleft}{\kern0pt}\isaconst{lvgKU}\ \isafree{Rv}{\isacharparenright}{\kern0pt}\ {\isacharparenleft}{\kern0pt}\isaconst{lvgKH}\ \isafree{Rv}{\isacharparenright}{\kern0pt}{\isacharparenright}{\kern0pt}\ {\isacharparenleft}{\kern0pt}\isaconst{sri{\isacharunderscore}{\kern0pt}tab{\isachardot}{\kern0pt}sgf{\isacharunderscore}{\kern0pt}gfix}\ {\isacharbraceleft}{\kern0pt}{\isadigit{1}}{\isadigit{0}}{\isacharcomma}{\kern0pt}\ {\isadigit{1}}{\isadigit{1}}{\isacharbraceright}{\kern0pt}\ \isaconst{lvnAr}{\isacharparenright}{\kern0pt}\ {\isacharparenleft}{\kern0pt}{\isasymlambda}{\isacharunderscore}{\kern0pt}\ {\isacharunderscore}{\kern0pt}{\isachardot}{\kern0pt}\ {\isacharbrackleft}{\kern0pt}{\isacharbrackright}{\kern0pt}{\isacharparenright}{\kern0pt}{\isacharparenright}{\kern0pt}\ \isabound{{\isasymTheta}}\ {\isacharparenleft}{\kern0pt}\isaconst{lvgTO}\ \isafree{Rv}\ {\isacharparenleft}{\kern0pt}\isaconst{lvgKU}\ \isafree{Rv}{\isacharparenright}{\kern0pt}\ {\isacharparenleft}{\kern0pt}\isaconst{lvgKH}\ \isafree{Rv}{\isacharparenright}{\kern0pt}\ \isavar{u}\ \isactrlbold {\isasymcdot}\ \isaconst{trP}\ \isactrlbold {\isadigit{0}}\ {\isacharparenleft}{\kern0pt}\isaconst{mkAppS}\ \isavar{C}\ {\isacharparenleft}{\kern0pt}\isaconst{trNumC}\ \isavar{y}{\isacharparenright}{\kern0pt}{\isacharparenright}{\kern0pt}\ {\isacharparenleft}{\kern0pt}\isactrlbold n\isaconst{Suc}\ {\isadigit{0}}{\isacharparenright}{\kern0pt}{\isacharparenright}{\kern0pt}{\isacharsemicolon}{\kern0pt}\ {\isasymAnd}\isabound{{\isasymTheta}}\ \isabound{v}{\isachardot}{\kern0pt}\ {\isasymlbrakk}\isaconst{wfcW}\ {\isacharparenleft}{\kern0pt}\isaconst{wftx}\ {\isacharbraceleft}{\kern0pt}{\isadigit{1}}{\isadigit{0}}{\isacharcomma}{\kern0pt}\ {\isadigit{1}}{\isadigit{1}}{\isacharbraceright}{\kern0pt}{\isacharparenright}{\kern0pt}\ \isabound{{\isasymTheta}}{\isacharsemicolon}{\kern0pt}\ {\isasymAnd}\isabound{{\isasymphi}}{\isachardot}{\kern0pt}\ \isaconst{prf{\isacharunderscore}{\kern0pt}derives{\isachardot}{\kern0pt}entails}\ {\isacharparenleft}{\kern0pt}\isaconst{sri{\isacharunderscore}{\kern0pt}host{\isachardot}{\kern0pt}sri{\isacharunderscore}{\kern0pt}derives}\ {\isacharbraceleft}{\kern0pt}{\isadigit{1}}{\isadigit{0}}{\isacharcomma}{\kern0pt}\ {\isadigit{1}}{\isadigit{1}}{\isacharbraceright}{\kern0pt}\ \isaconst{lvnAr}\ {\isacharparenleft}{\kern0pt}\isaconst{lvgAnte}\ \isafree{Rv}\ {\isacharparenleft}{\kern0pt}\isaconst{lvgKU}\ \isafree{Rv}{\isacharparenright}{\kern0pt}\ {\isacharparenleft}{\kern0pt}\isaconst{lvgKH}\ \isafree{Rv}{\isacharparenright}{\kern0pt}{\isacharparenright}{\kern0pt}\ {\isacharparenleft}{\kern0pt}\isaconst{sri{\isacharunderscore}{\kern0pt}tab{\isachardot}{\kern0pt}sgf{\isacharunderscore}{\kern0pt}gfix}\ {\isacharbraceleft}{\kern0pt}{\isadigit{1}}{\isadigit{0}}{\isacharcomma}{\kern0pt}\ {\isadigit{1}}{\isadigit{1}}{\isacharbraceright}{\kern0pt}\ \isaconst{lvnAr}{\isacharparenright}{\kern0pt}\ {\isacharparenleft}{\kern0pt}{\isasymlambda}{\isacharunderscore}{\kern0pt}\ {\isacharunderscore}{\kern0pt}{\isachardot}{\kern0pt}\ {\isacharbrackleft}{\kern0pt}{\isacharbrackright}{\kern0pt}{\isacharparenright}{\kern0pt}{\isacharparenright}{\kern0pt}\ \isavar{{\isasymDelta}}\ \isabound{{\isasymphi}}\ {\isasymLongrightarrow}\ \isaconst{prf{\isacharunderscore}{\kern0pt}derives{\isachardot}{\kern0pt}entails}\ {\isacharparenleft}{\kern0pt}\isaconst{sri{\isacharunderscore}{\kern0pt}host{\isachardot}{\kern0pt}sri{\isacharunderscore}{\kern0pt}derives}\ {\isacharbraceleft}{\kern0pt}{\isadigit{1}}{\isadigit{0}}{\isacharcomma}{\kern0pt}\ {\isadigit{1}}{\isadigit{1}}{\isacharbraceright}{\kern0pt}\ \isaconst{lvnAr}\ {\isacharparenleft}{\kern0pt}\isaconst{lvgAnte}\ \isafree{Rv}\ {\isacharparenleft}{\kern0pt}\isaconst{lvgKU}\ \isafree{Rv}{\isacharparenright}{\kern0pt}\ {\isacharparenleft}{\kern0pt}\isaconst{lvgKH}\ \isafree{Rv}{\isacharparenright}{\kern0pt}{\isacharparenright}{\kern0pt}\ {\isacharparenleft}{\kern0pt}\isaconst{sri{\isacharunderscore}{\kern0pt}tab{\isachardot}{\kern0pt}sgf{\isacharunderscore}{\kern0pt}gfix}\ {\isacharbraceleft}{\kern0pt}{\isadigit{1}}{\isadigit{0}}{\isacharcomma}{\kern0pt}\ {\isadigit{1}}{\isadigit{1}}{\isacharbraceright}{\kern0pt}\ \isaconst{lvnAr}{\isacharparenright}{\kern0pt}\ {\isacharparenleft}{\kern0pt}{\isasymlambda}{\isacharunderscore}{\kern0pt}\ {\isacharunderscore}{\kern0pt}{\isachardot}{\kern0pt}\ {\isacharbrackleft}{\kern0pt}{\isacharbrackright}{\kern0pt}{\isacharparenright}{\kern0pt}{\isacharparenright}{\kern0pt}\ \isabound{{\isasymTheta}}\ \isabound{{\isasymphi}}{\isacharsemicolon}{\kern0pt}\ \isaconst{wft}\ \isabound{v}{\isacharsemicolon}{\kern0pt}\ \isaconst{prf{\isacharunderscore}{\kern0pt}derives{\isachardot}{\kern0pt}entails}\ {\isacharparenleft}{\kern0pt}\isaconst{sri{\isacharunderscore}{\kern0pt}host{\isachardot}{\kern0pt}sri{\isacharunderscore}{\kern0pt}derives}\ {\isacharbraceleft}{\kern0pt}{\isadigit{1}}{\isadigit{0}}{\isacharcomma}{\kern0pt}\ {\isadigit{1}}{\isadigit{1}}{\isacharbraceright}{\kern0pt}\ \isaconst{lvnAr}\ {\isacharparenleft}{\kern0pt}\isaconst{lvgAnte}\ \isafree{Rv}\ {\isacharparenleft}{\kern0pt}\isaconst{lvgKU}\ \isafree{Rv}{\isacharparenright}{\kern0pt}\ {\isacharparenleft}{\kern0pt}\isaconst{lvgKH}\ \isafree{Rv}{\isacharparenright}{\kern0pt}{\isacharparenright}{\kern0pt}\ {\isacharparenleft}{\kern0pt}\isaconst{sri{\isacharunderscore}{\kern0pt}tab{\isachardot}{\kern0pt}sgf{\isacharunderscore}{\kern0pt}gfix}\ {\isacharbraceleft}{\kern0pt}{\isadigit{1}}{\isadigit{0}}{\isacharcomma}{\kern0pt}\ {\isadigit{1}}{\isadigit{1}}{\isacharbraceright}{\kern0pt}\ \isaconst{lvnAr}{\isacharparenright}{\kern0pt}\ {\isacharparenleft}{\kern0pt}{\isasymlambda}{\isacharunderscore}{\kern0pt}\ {\isacharunderscore}{\kern0pt}{\isachardot}{\kern0pt}\ {\isacharbrackleft}{\kern0pt}{\isacharbrackright}{\kern0pt}{\isacharparenright}{\kern0pt}{\isacharparenright}{\kern0pt}\ \isabound{{\isasymTheta}}\ {\isacharparenleft}{\kern0pt}\isabound{v}\ \isactrlbold N{\isacharparenright}{\kern0pt}{\isacharsemicolon}{\kern0pt}\ \isaconst{prf{\isacharunderscore}{\kern0pt}derives{\isachardot}{\kern0pt}entails}\ {\isacharparenleft}{\kern0pt}\isaconst{sri{\isacharunderscore}{\kern0pt}host{\isachardot}{\kern0pt}sri{\isacharunderscore}{\kern0pt}derives}\ {\isacharbraceleft}{\kern0pt}{\isadigit{1}}{\isadigit{0}}{\isacharcomma}{\kern0pt}\ {\isadigit{1}}{\isadigit{1}}{\isacharbraceright}{\kern0pt}\ \isaconst{lvnAr}\ {\isacharparenleft}{\kern0pt}\isaconst{lvgAnte}\ \isafree{Rv}\ {\isacharparenleft}{\kern0pt}\isaconst{lvgKU}\ \isafree{Rv}{\isacharparenright}{\kern0pt}\ {\isacharparenleft}{\kern0pt}\isaconst{lvgKH}\ \isafree{Rv}{\isacharparenright}{\kern0pt}{\isacharparenright}{\kern0pt}\ {\isacharparenleft}{\kern0pt}\isaconst{sri{\isacharunderscore}{\kern0pt}tab{\isachardot}{\kern0pt}sgf{\isacharunderscore}{\kern0pt}gfix}\ {\isacharbraceleft}{\kern0pt}{\isadigit{1}}{\isadigit{0}}{\isacharcomma}{\kern0pt}\ {\isadigit{1}}{\isadigit{1}}{\isacharbraceright}{\kern0pt}\ \isaconst{lvnAr}{\isacharparenright}{\kern0pt}\ {\isacharparenleft}{\kern0pt}{\isasymlambda}{\isacharunderscore}{\kern0pt}\ {\isacharunderscore}{\kern0pt}{\isachardot}{\kern0pt}\ {\isacharbrackleft}{\kern0pt}{\isacharbrackright}{\kern0pt}{\isacharparenright}{\kern0pt}{\isacharparenright}{\kern0pt}\ \isabound{{\isasymTheta}}\ {\isacharparenleft}{\kern0pt}\isafree{Rv}\ \isactrlbold {\isasymcdot}\ \isabound{v}\ \isactrlbold {\isasymcdot}\ \isavar{u}{\isacharparenright}{\kern0pt}{\isasymrbrakk}\ {\isasymLongrightarrow}\ \isaconst{prf{\isacharunderscore}{\kern0pt}derives{\isachardot}{\kern0pt}entails}\ {\isacharparenleft}{\kern0pt}\isaconst{sri{\isacharunderscore}{\kern0pt}host{\isachardot}{\kern0pt}sri{\isacharunderscore}{\kern0pt}derives}\ {\isacharbraceleft}{\kern0pt}{\isadigit{1}}{\isadigit{0}}{\isacharcomma}{\kern0pt}\ {\isadigit{1}}{\isadigit{1}}{\isacharbraceright}{\kern0pt}\ \isaconst{lvnAr}\ {\isacharparenleft}{\kern0pt}\isaconst{lvgAnte}\ \isafree{Rv}\ {\isacharparenleft}{\kern0pt}\isaconst{lvgKU}\ \isafree{Rv}{\isacharparenright}{\kern0pt}\ {\isacharparenleft}{\kern0pt}\isaconst{lvgKH}\ \isafree{Rv}{\isacharparenright}{\kern0pt}{\isacharparenright}{\kern0pt}\ {\isacharparenleft}{\kern0pt}\isaconst{sri{\isacharunderscore}{\kern0pt}tab{\isachardot}{\kern0pt}sgf{\isacharunderscore}{\kern0pt}gfix}\ {\isacharbraceleft}{\kern0pt}{\isadigit{1}}{\isadigit{0}}{\isacharcomma}{\kern0pt}\ {\isadigit{1}}{\isadigit{1}}{\isacharbraceright}{\kern0pt}\ \isaconst{lvnAr}{\isacharparenright}{\kern0pt}\ {\isacharparenleft}{\kern0pt}{\isasymlambda}{\isacharunderscore}{\kern0pt}\ {\isacharunderscore}{\kern0pt}{\isachardot}{\kern0pt}\ {\isacharbrackleft}{\kern0pt}{\isacharbrackright}{\kern0pt}{\isacharparenright}{\kern0pt}{\isacharparenright}{\kern0pt}\ \isabound{{\isasymTheta}}\ {\isacharparenleft}{\kern0pt}\isaconst{bsub}\ \isabound{v}\ {\isacharparenleft}{\kern0pt}\isaconst{lvw{\isacharunderscore}{\kern0pt}Mg}\ \isafree{Rv}{\isacharparenright}{\kern0pt}{\isacharparenright}{\kern0pt}{\isasymrbrakk}\ {\isasymLongrightarrow}\ \isaconst{prf{\isacharunderscore}{\kern0pt}derives{\isachardot}{\kern0pt}entails}\ {\isacharparenleft}{\kern0pt}\isaconst{sri{\isacharunderscore}{\kern0pt}host{\isachardot}{\kern0pt}sri{\isacharunderscore}{\kern0pt}derives}\ {\isacharbraceleft}{\kern0pt}{\isadigit{1}}{\isadigit{0}}{\isacharcomma}{\kern0pt}\ {\isadigit{1}}{\isadigit{1}}{\isacharbraceright}{\kern0pt}\ \isaconst{lvnAr}\ {\isacharparenleft}{\kern0pt}\isaconst{lvgAnte}\ \isafree{Rv}\ {\isacharparenleft}{\kern0pt}\isaconst{lvgKU}\ \isafree{Rv}{\isacharparenright}{\kern0pt}\ {\isacharparenleft}{\kern0pt}\isaconst{lvgKH}\ \isafree{Rv}{\isacharparenright}{\kern0pt}{\isacharparenright}{\kern0pt}\ {\isacharparenleft}{\kern0pt}\isaconst{sri{\isacharunderscore}{\kern0pt}tab{\isachardot}{\kern0pt}sgf{\isacharunderscore}{\kern0pt}gfix}\ {\isacharbraceleft}{\kern0pt}{\isadigit{1}}{\isadigit{0}}{\isacharcomma}{\kern0pt}\ {\isadigit{1}}{\isadigit{1}}{\isacharbraceright}{\kern0pt}\ \isaconst{lvnAr}{\isacharparenright}{\kern0pt}\ {\isacharparenleft}{\kern0pt}{\isasymlambda}{\isacharunderscore}{\kern0pt}\ {\isacharunderscore}{\kern0pt}{\isachardot}{\kern0pt}\ {\isacharbrackleft}{\kern0pt}{\isacharbrackright}{\kern0pt}{\isacharparenright}{\kern0pt}{\isacharparenright}{\kern0pt}\ \isavar{{\isasymDelta}}\ {\isacharparenleft}{\kern0pt}\isaconst{lvgTO}\ \isafree{Rv}\ {\isacharparenleft}{\kern0pt}\isaconst{lvgKU}\ \isafree{Rv}{\isacharparenright}{\kern0pt}\ {\isacharparenleft}{\kern0pt}\isaconst{lvgKH}\ \isafree{Rv}{\isacharparenright}{\kern0pt}\ \isavar{u}\ \isactrlbold {\isasymcdot}\ \isaconst{trP}\ \isactrlbold {\isadigit{0}}\ {\isacharparenleft}{\kern0pt}\isaconst{lvpRcO}\ \isavar{C}\ \isavar{w}\ \isavar{x}\ \isavar{y}{\isacharparenright}{\kern0pt}\ {\isacharparenleft}{\kern0pt}\isactrlbold n\isaconst{Suc}\ {\isadigit{0}}{\isacharparenright}{\kern0pt}{\isacharparenright}{\kern0pt}}%
}%
\SNIP{SIGA-Paper-Statements:context:lvg+6-0}{%
\isakeywordONE{context}\isamarkupfalse%
\ lvg%
}%
\SNIP{SIGA-Paper-Statements:thm:tcm-lvwMg-0}{%
\isakeywordONE{thm}\isamarkupfalse%
\ tcm{\isacharunderscore}{\kern0pt}lvwMg%
\isanewline%
}%
\SNIP{SIGA-Paper-Statements:thm:tcm-lvwMg-1}{%
\isa{{\isasymlbrakk}\isaconst{wfcW}\ {\isacharparenleft}{\kern0pt}\isaconst{wftx}\ {\isacharbraceleft}{\kern0pt}{\isadigit{1}}{\isadigit{0}}{\isacharcomma}{\kern0pt}\ {\isadigit{1}}{\isadigit{1}}{\isacharbraceright}{\kern0pt}{\isacharparenright}{\kern0pt}\ \isavar{{\isasymTheta}}{\isacharsemicolon}{\kern0pt}\ \isaconst{prf{\isacharunderscore}{\kern0pt}derives{\isachardot}{\kern0pt}entails}\ {\isacharparenleft}{\kern0pt}\isaconst{sri{\isacharunderscore}{\kern0pt}host{\isachardot}{\kern0pt}sri{\isacharunderscore}{\kern0pt}derives}\ {\isacharbraceleft}{\kern0pt}{\isadigit{1}}{\isadigit{0}}{\isacharcomma}{\kern0pt}\ {\isadigit{1}}{\isadigit{1}}{\isacharbraceright}{\kern0pt}\ \isaconst{lvnAr}\ {\isacharparenleft}{\kern0pt}\isaconst{lvgAnte}\ \isafree{Rv}\ {\isacharparenleft}{\kern0pt}\isaconst{lvgKU}\ \isafree{Rv}{\isacharparenright}{\kern0pt}\ {\isacharparenleft}{\kern0pt}\isaconst{lvgKH}\ \isafree{Rv}{\isacharparenright}{\kern0pt}{\isacharparenright}{\kern0pt}\ {\isacharparenleft}{\kern0pt}\isaconst{sri{\isacharunderscore}{\kern0pt}tab{\isachardot}{\kern0pt}sgf{\isacharunderscore}{\kern0pt}gfix}\ {\isacharbraceleft}{\kern0pt}{\isadigit{1}}{\isadigit{0}}{\isacharcomma}{\kern0pt}\ {\isadigit{1}}{\isadigit{1}}{\isacharbraceright}{\kern0pt}\ \isaconst{lvnAr}{\isacharparenright}{\kern0pt}\ {\isacharparenleft}{\kern0pt}{\isasymlambda}{\isacharunderscore}{\kern0pt}\ {\isacharunderscore}{\kern0pt}{\isachardot}{\kern0pt}\ {\isacharbrackleft}{\kern0pt}{\isacharbrackright}{\kern0pt}{\isacharparenright}{\kern0pt}{\isacharparenright}{\kern0pt}\ \isavar{{\isasymTheta}}\ {\isacharparenleft}{\kern0pt}\isavar{v}\ \isactrlbold N{\isacharparenright}{\kern0pt}{\isasymrbrakk}\ {\isasymLongrightarrow}\ \isaconst{prf{\isacharunderscore}{\kern0pt}derives{\isachardot}{\kern0pt}entails}\ {\isacharparenleft}{\kern0pt}\isaconst{sri{\isacharunderscore}{\kern0pt}host{\isachardot}{\kern0pt}sri{\isacharunderscore}{\kern0pt}derives}\ {\isacharbraceleft}{\kern0pt}{\isadigit{1}}{\isadigit{0}}{\isacharcomma}{\kern0pt}\ {\isadigit{1}}{\isadigit{1}}{\isacharbraceright}{\kern0pt}\ \isaconst{lvnAr}\ {\isacharparenleft}{\kern0pt}\isaconst{lvgAnte}\ \isafree{Rv}\ {\isacharparenleft}{\kern0pt}\isaconst{lvgKU}\ \isafree{Rv}{\isacharparenright}{\kern0pt}\ {\isacharparenleft}{\kern0pt}\isaconst{lvgKH}\ \isafree{Rv}{\isacharparenright}{\kern0pt}{\isacharparenright}{\kern0pt}\ {\isacharparenleft}{\kern0pt}\isaconst{sri{\isacharunderscore}{\kern0pt}tab{\isachardot}{\kern0pt}sgf{\isacharunderscore}{\kern0pt}gfix}\ {\isacharbraceleft}{\kern0pt}{\isadigit{1}}{\isadigit{0}}{\isacharcomma}{\kern0pt}\ {\isadigit{1}}{\isadigit{1}}{\isacharbraceright}{\kern0pt}\ \isaconst{lvnAr}{\isacharparenright}{\kern0pt}\ {\isacharparenleft}{\kern0pt}{\isasymlambda}{\isacharunderscore}{\kern0pt}\ {\isacharunderscore}{\kern0pt}{\isachardot}{\kern0pt}\ {\isacharbrackleft}{\kern0pt}{\isacharbrackright}{\kern0pt}{\isacharparenright}{\kern0pt}{\isacharparenright}{\kern0pt}\ \isavar{{\isasymTheta}}\ {\isacharparenleft}{\kern0pt}\isaconst{bsub}\ \isavar{v}\ {\isacharparenleft}{\kern0pt}\isaconst{lvw{\isacharunderscore}{\kern0pt}Mg}\ \isafree{Rv}{\isacharparenright}{\kern0pt}{\isacharparenright}{\kern0pt}}%
}%
\SNIP{SIGA-Paper-Statements:thm:lvw-Sing-0}{%
\isakeywordONE{thm}\isamarkupfalse%
\ lvw{\isacharunderscore}{\kern0pt}Sing%
\isanewline%
}%
\SNIP{SIGA-Paper-Statements:thm:lvw-Sing-1}{%
\isa{\isaconst{wfcW}\ {\isacharparenleft}{\kern0pt}\isaconst{wftx}\ {\isacharbraceleft}{\kern0pt}{\isadigit{1}}{\isadigit{0}}{\isacharcomma}{\kern0pt}\ {\isadigit{1}}{\isadigit{1}}{\isacharbraceright}{\kern0pt}{\isacharparenright}{\kern0pt}\ \isavar{{\isasymGamma}}\ {\isasymLongrightarrow}\ \isaconst{prf{\isacharunderscore}{\kern0pt}derives{\isachardot}{\kern0pt}entails}\ {\isacharparenleft}{\kern0pt}\isaconst{sri{\isacharunderscore}{\kern0pt}host{\isachardot}{\kern0pt}sri{\isacharunderscore}{\kern0pt}derives}\ {\isacharbraceleft}{\kern0pt}{\isadigit{1}}{\isadigit{0}}{\isacharcomma}{\kern0pt}\ {\isadigit{1}}{\isadigit{1}}{\isacharbraceright}{\kern0pt}\ \isaconst{lvnAr}\ {\isacharparenleft}{\kern0pt}\isaconst{lvgAnte}\ \isafree{Rv}\ {\isacharparenleft}{\kern0pt}\isaconst{lvgKU}\ \isafree{Rv}{\isacharparenright}{\kern0pt}\ {\isacharparenleft}{\kern0pt}\isaconst{lvgKH}\ \isafree{Rv}{\isacharparenright}{\kern0pt}{\isacharparenright}{\kern0pt}\ {\isacharparenleft}{\kern0pt}\isaconst{sri{\isacharunderscore}{\kern0pt}tab{\isachardot}{\kern0pt}sgf{\isacharunderscore}{\kern0pt}gfix}\ {\isacharbraceleft}{\kern0pt}{\isadigit{1}}{\isadigit{0}}{\isacharcomma}{\kern0pt}\ {\isadigit{1}}{\isadigit{1}}{\isacharbraceright}{\kern0pt}\ \isaconst{lvnAr}{\isacharparenright}{\kern0pt}\ {\isacharparenleft}{\kern0pt}{\isasymlambda}{\isacharunderscore}{\kern0pt}\ {\isacharunderscore}{\kern0pt}{\isachardot}{\kern0pt}\ {\isacharbrackleft}{\kern0pt}{\isacharbrackright}{\kern0pt}{\isacharparenright}{\kern0pt}{\isacharparenright}{\kern0pt}\ \isavar{{\isasymGamma}}\ {\isacharparenleft}{\kern0pt}\isaconst{lvw{\isacharunderscore}{\kern0pt}SinSg}\ \isafree{Rv}{\isacharparenright}{\kern0pt}}%
}%
\SNIP{SIGA-Paper-Statements:thm:lvw-Soutg-0}{%
\isakeywordONE{thm}\isamarkupfalse%
\ lvw{\isacharunderscore}{\kern0pt}Soutg%
\isanewline%
}%
\SNIP{SIGA-Paper-Statements:thm:lvw-Soutg-1}{%
\isa{\isaconst{wfcW}\ {\isacharparenleft}{\kern0pt}\isaconst{wftx}\ {\isacharbraceleft}{\kern0pt}{\isadigit{1}}{\isadigit{0}}{\isacharcomma}{\kern0pt}\ {\isadigit{1}}{\isadigit{1}}{\isacharbraceright}{\kern0pt}{\isacharparenright}{\kern0pt}\ \isavar{{\isasymGamma}}\ {\isasymLongrightarrow}\ \isaconst{prf{\isacharunderscore}{\kern0pt}derives{\isachardot}{\kern0pt}entails}\ {\isacharparenleft}{\kern0pt}\isaconst{sri{\isacharunderscore}{\kern0pt}host{\isachardot}{\kern0pt}sri{\isacharunderscore}{\kern0pt}derives}\ {\isacharbraceleft}{\kern0pt}{\isadigit{1}}{\isadigit{0}}{\isacharcomma}{\kern0pt}\ {\isadigit{1}}{\isadigit{1}}{\isacharbraceright}{\kern0pt}\ \isaconst{lvnAr}\ {\isacharparenleft}{\kern0pt}\isaconst{lvgAnte}\ \isafree{Rv}\ {\isacharparenleft}{\kern0pt}\isaconst{lvgKU}\ \isafree{Rv}{\isacharparenright}{\kern0pt}\ {\isacharparenleft}{\kern0pt}\isaconst{lvgKH}\ \isafree{Rv}{\isacharparenright}{\kern0pt}{\isacharparenright}{\kern0pt}\ {\isacharparenleft}{\kern0pt}\isaconst{sri{\isacharunderscore}{\kern0pt}tab{\isachardot}{\kern0pt}sgf{\isacharunderscore}{\kern0pt}gfix}\ {\isacharbraceleft}{\kern0pt}{\isadigit{1}}{\isadigit{0}}{\isacharcomma}{\kern0pt}\ {\isadigit{1}}{\isadigit{1}}{\isacharbraceright}{\kern0pt}\ \isaconst{lvnAr}{\isacharparenright}{\kern0pt}\ {\isacharparenleft}{\kern0pt}{\isasymlambda}{\isacharunderscore}{\kern0pt}\ {\isacharunderscore}{\kern0pt}{\isachardot}{\kern0pt}\ {\isacharbrackleft}{\kern0pt}{\isacharbrackright}{\kern0pt}{\isacharparenright}{\kern0pt}{\isacharparenright}{\kern0pt}\ \isavar{{\isasymGamma}}\ {\isacharparenleft}{\kern0pt}\isaconst{lvw{\isacharunderscore}{\kern0pt}SoutSg}\ \isafree{Rv}{\isacharparenright}{\kern0pt}}%
}%
\SNIP{SIGA-Paper-Statements:context:rga+73-0}{%
\isakeywordONE{context}\isamarkupfalse%
\ rga%
}%
\SNIP{SIGA-Paper-Statements:thm:tc0-tout-set-0}{%
\isakeywordONE{thm}\isamarkupfalse%
\ tc{\isadigit{0}}{\isacharunderscore}{\kern0pt}tout{\isacharunderscore}{\kern0pt}set%
\isanewline%
}%
\SNIP{SIGA-Paper-Statements:thm:tc0-tout-set-1}{%
\isa{{\isasymlbrakk}\isaconst{wfcW}\ {\isacharparenleft}{\kern0pt}\isaconst{wftx}\ {\isacharbraceleft}{\kern0pt}{\isadigit{1}}{\isadigit{0}}{\isacharcomma}{\kern0pt}\ {\isadigit{1}}{\isadigit{1}}{\isacharbraceright}{\kern0pt}{\isacharparenright}{\kern0pt}\ \isavar{{\isasymDelta}}{\isacharsemicolon}{\kern0pt}\ \isaconst{wft}\ \isavar{u}{\isacharsemicolon}{\kern0pt}\ \isaconst{wft}\ \isavar{y}{\isacharsemicolon}{\kern0pt}\ \isaconst{prf{\isacharunderscore}{\kern0pt}derives{\isachardot}{\kern0pt}entails}\ {\isacharparenleft}{\kern0pt}\isaconst{sri{\isacharunderscore}{\kern0pt}host{\isachardot}{\kern0pt}sri{\isacharunderscore}{\kern0pt}derives}\ {\isacharbraceleft}{\kern0pt}{\isadigit{1}}{\isadigit{0}}{\isacharcomma}{\kern0pt}\ {\isadigit{1}}{\isadigit{1}}{\isacharbraceright}{\kern0pt}\ \isaconst{lvnAr}\ {\isacharparenleft}{\kern0pt}\isaconst{lvnAnte}\ \isaconst{lvnKU}\ \isaconst{lvnKH}{\isacharparenright}{\kern0pt}\ {\isacharparenleft}{\kern0pt}\isaconst{sri{\isacharunderscore}{\kern0pt}tab{\isachardot}{\kern0pt}sgf{\isacharunderscore}{\kern0pt}gfix}\ {\isacharbraceleft}{\kern0pt}{\isadigit{1}}{\isadigit{0}}{\isacharcomma}{\kern0pt}\ {\isadigit{1}}{\isadigit{1}}{\isacharbraceright}{\kern0pt}\ \isaconst{lvnAr}{\isacharparenright}{\kern0pt}\ {\isacharparenleft}{\kern0pt}{\isasymlambda}{\isacharunderscore}{\kern0pt}\ {\isacharunderscore}{\kern0pt}{\isachardot}{\kern0pt}\ {\isacharbrackleft}{\kern0pt}{\isacharbrackright}{\kern0pt}{\isacharparenright}{\kern0pt}{\isacharparenright}{\kern0pt}\ \isavar{{\isasymDelta}}\ {\isacharparenleft}{\kern0pt}\isavar{y}\ \isactrlbold N{\isacharparenright}{\kern0pt}{\isacharsemicolon}{\kern0pt}\ \isaconst{prf{\isacharunderscore}{\kern0pt}derives{\isachardot}{\kern0pt}entails}\ {\isacharparenleft}{\kern0pt}\isaconst{sri{\isacharunderscore}{\kern0pt}host{\isachardot}{\kern0pt}sri{\isacharunderscore}{\kern0pt}derives}\ {\isacharbraceleft}{\kern0pt}{\isadigit{1}}{\isadigit{0}}{\isacharcomma}{\kern0pt}\ {\isadigit{1}}{\isadigit{1}}{\isacharbraceright}{\kern0pt}\ \isaconst{lvnAr}\ {\isacharparenleft}{\kern0pt}\isaconst{lvnAnte}\ \isaconst{lvnKU}\ \isaconst{lvnKH}{\isacharparenright}{\kern0pt}\ {\isacharparenleft}{\kern0pt}\isaconst{sri{\isacharunderscore}{\kern0pt}tab{\isachardot}{\kern0pt}sgf{\isacharunderscore}{\kern0pt}gfix}\ {\isacharbraceleft}{\kern0pt}{\isadigit{1}}{\isadigit{0}}{\isacharcomma}{\kern0pt}\ {\isadigit{1}}{\isadigit{1}}{\isacharbraceright}{\kern0pt}\ \isaconst{lvnAr}{\isacharparenright}{\kern0pt}\ {\isacharparenleft}{\kern0pt}{\isasymlambda}{\isacharunderscore}{\kern0pt}\ {\isacharunderscore}{\kern0pt}{\isachardot}{\kern0pt}\ {\isacharbrackleft}{\kern0pt}{\isacharbrackright}{\kern0pt}{\isacharparenright}{\kern0pt}{\isacharparenright}{\kern0pt}\ \isavar{{\isasymDelta}}\ {\isacharparenleft}{\kern0pt}\isaconst{lvnTO}\ \isaconst{lvnKU}\ \isaconst{lvnKH}\ \isavar{u}\ \isactrlbold {\isasymcdot}\ \isaconst{trP}\ \isactrlbold {\isadigit{0}}\ {\isacharparenleft}{\kern0pt}\isaconst{mkAppS}\ {\isacharparenleft}{\kern0pt}\isactrlbold n{\isasymlbrace}\isaconst{trmGfix}\ \isaconst{tc{\isadigit{0}}{\isacharunderscore}{\kern0pt}Phi{\isadigit{0}}}{\isasymrbrace}{\isacharparenright}{\kern0pt}\ {\isacharparenleft}{\kern0pt}\isaconst{trNumC}\ \isavar{y}{\isacharparenright}{\kern0pt}{\isacharparenright}{\kern0pt}\ {\isacharparenleft}{\kern0pt}\isactrlbold n\isaconst{Suc}\ {\isadigit{0}}{\isacharparenright}{\kern0pt}{\isacharparenright}{\kern0pt}{\isasymrbrakk}\ {\isasymLongrightarrow}\ \isaconst{prf{\isacharunderscore}{\kern0pt}derives{\isachardot}{\kern0pt}entails}\ {\isacharparenleft}{\kern0pt}\isaconst{sri{\isacharunderscore}{\kern0pt}host{\isachardot}{\kern0pt}sri{\isacharunderscore}{\kern0pt}derives}\ {\isacharbraceleft}{\kern0pt}{\isadigit{1}}{\isadigit{0}}{\isacharcomma}{\kern0pt}\ {\isadigit{1}}{\isadigit{1}}{\isacharbraceright}{\kern0pt}\ \isaconst{lvnAr}\ {\isacharparenleft}{\kern0pt}\isaconst{lvnAnte}\ \isaconst{lvnKU}\ \isaconst{lvnKH}{\isacharparenright}{\kern0pt}\ {\isacharparenleft}{\kern0pt}\isaconst{sri{\isacharunderscore}{\kern0pt}tab{\isachardot}{\kern0pt}sgf{\isacharunderscore}{\kern0pt}gfix}\ {\isacharbraceleft}{\kern0pt}{\isadigit{1}}{\isadigit{0}}{\isacharcomma}{\kern0pt}\ {\isadigit{1}}{\isadigit{1}}{\isacharbraceright}{\kern0pt}\ \isaconst{lvnAr}{\isacharparenright}{\kern0pt}\ {\isacharparenleft}{\kern0pt}{\isasymlambda}{\isacharunderscore}{\kern0pt}\ {\isacharunderscore}{\kern0pt}{\isachardot}{\kern0pt}\ {\isacharbrackleft}{\kern0pt}{\isacharbrackright}{\kern0pt}{\isacharparenright}{\kern0pt}{\isacharparenright}{\kern0pt}\ \isavar{{\isasymDelta}}\ {\isacharparenleft}{\kern0pt}\isaconst{tc{\isadigit{0}}{\isacharunderscore}{\kern0pt}Set}\ \isavar{y}{\isacharparenright}{\kern0pt}}%
}%
\SNIP{SIGA-Paper-Statements:thm:tc0-V-mem-set-0}{%
\isakeywordONE{thm}\isamarkupfalse%
\ tc{\isadigit{0}}{\isacharunderscore}{\kern0pt}V{\isacharunderscore}{\kern0pt}mem{\isacharunderscore}{\kern0pt}set%
\isanewline%
}%
\SNIP{SIGA-Paper-Statements:thm:tc0-V-mem-set-1}{%
\isa{{\isasymlbrakk}\isaconst{wfcW}\ {\isacharparenleft}{\kern0pt}\isaconst{wftx}\ {\isacharbraceleft}{\kern0pt}{\isadigit{1}}{\isadigit{0}}{\isacharcomma}{\kern0pt}\ {\isadigit{1}}{\isadigit{1}}{\isacharbraceright}{\kern0pt}{\isacharparenright}{\kern0pt}\ \isavar{{\isasymDelta}}{\isacharsemicolon}{\kern0pt}\ \isaconst{wft}\ \isavar{u}{\isacharsemicolon}{\kern0pt}\ \isaconst{wft}\ \isavar{y}{\isacharsemicolon}{\kern0pt}\ \isaconst{prf{\isacharunderscore}{\kern0pt}derives{\isachardot}{\kern0pt}entails}\ {\isacharparenleft}{\kern0pt}\isaconst{sri{\isacharunderscore}{\kern0pt}host{\isachardot}{\kern0pt}sri{\isacharunderscore}{\kern0pt}derives}\ {\isacharbraceleft}{\kern0pt}{\isadigit{1}}{\isadigit{0}}{\isacharcomma}{\kern0pt}\ {\isadigit{1}}{\isadigit{1}}{\isacharbraceright}{\kern0pt}\ \isaconst{lvnAr}\ {\isacharparenleft}{\kern0pt}\isaconst{lvnAnte}\ \isaconst{lvnKU}\ \isaconst{lvnKH}{\isacharparenright}{\kern0pt}\ {\isacharparenleft}{\kern0pt}\isaconst{sri{\isacharunderscore}{\kern0pt}tab{\isachardot}{\kern0pt}sgf{\isacharunderscore}{\kern0pt}gfix}\ {\isacharbraceleft}{\kern0pt}{\isadigit{1}}{\isadigit{0}}{\isacharcomma}{\kern0pt}\ {\isadigit{1}}{\isadigit{1}}{\isacharbraceright}{\kern0pt}\ \isaconst{lvnAr}{\isacharparenright}{\kern0pt}\ {\isacharparenleft}{\kern0pt}{\isasymlambda}{\isacharunderscore}{\kern0pt}\ {\isacharunderscore}{\kern0pt}{\isachardot}{\kern0pt}\ {\isacharbrackleft}{\kern0pt}{\isacharbrackright}{\kern0pt}{\isacharparenright}{\kern0pt}{\isacharparenright}{\kern0pt}\ \isavar{{\isasymDelta}}\ {\isacharparenleft}{\kern0pt}\isavar{y}\ \isactrlbold N{\isacharparenright}{\kern0pt}{\isacharsemicolon}{\kern0pt}\ \isaconst{prf{\isacharunderscore}{\kern0pt}derives{\isachardot}{\kern0pt}entails}\ {\isacharparenleft}{\kern0pt}\isaconst{sri{\isacharunderscore}{\kern0pt}host{\isachardot}{\kern0pt}sri{\isacharunderscore}{\kern0pt}derives}\ {\isacharbraceleft}{\kern0pt}{\isadigit{1}}{\isadigit{0}}{\isacharcomma}{\kern0pt}\ {\isadigit{1}}{\isadigit{1}}{\isacharbraceright}{\kern0pt}\ \isaconst{lvnAr}\ {\isacharparenleft}{\kern0pt}\isaconst{lvnAnte}\ \isaconst{lvnKU}\ \isaconst{lvnKH}{\isacharparenright}{\kern0pt}\ {\isacharparenleft}{\kern0pt}\isaconst{sri{\isacharunderscore}{\kern0pt}tab{\isachardot}{\kern0pt}sgf{\isacharunderscore}{\kern0pt}gfix}\ {\isacharbraceleft}{\kern0pt}{\isadigit{1}}{\isadigit{0}}{\isacharcomma}{\kern0pt}\ {\isadigit{1}}{\isadigit{1}}{\isacharbraceright}{\kern0pt}\ \isaconst{lvnAr}{\isacharparenright}{\kern0pt}\ {\isacharparenleft}{\kern0pt}{\isasymlambda}{\isacharunderscore}{\kern0pt}\ {\isacharunderscore}{\kern0pt}{\isachardot}{\kern0pt}\ {\isacharbrackleft}{\kern0pt}{\isacharbrackright}{\kern0pt}{\isacharparenright}{\kern0pt}{\isacharparenright}{\kern0pt}\ \isavar{{\isasymDelta}}\ {\isacharparenleft}{\kern0pt}\isaconst{lvnAnte}\ \isaconst{lvnKU}\ \isaconst{lvnKH}\ {\isadigit{1}}{\isadigit{0}}\ {\isacharbrackleft}{\kern0pt}\isavar{u}{\isacharcomma}{\kern0pt}\ \isaconst{tc{\isadigit{0}}{\isacharunderscore}{\kern0pt}W}\ \isaconst{tc{\isadigit{0}}{\isacharunderscore}{\kern0pt}cS}\ \isavar{y}{\isacharbrackright}{\kern0pt}{\isacharparenright}{\kern0pt}{\isasymrbrakk}\ {\isasymLongrightarrow}\ \isaconst{prf{\isacharunderscore}{\kern0pt}derives{\isachardot}{\kern0pt}entails}\ {\isacharparenleft}{\kern0pt}\isaconst{sri{\isacharunderscore}{\kern0pt}host{\isachardot}{\kern0pt}sri{\isacharunderscore}{\kern0pt}derives}\ {\isacharbraceleft}{\kern0pt}{\isadigit{1}}{\isadigit{0}}{\isacharcomma}{\kern0pt}\ {\isadigit{1}}{\isadigit{1}}{\isacharbraceright}{\kern0pt}\ \isaconst{lvnAr}\ {\isacharparenleft}{\kern0pt}\isaconst{lvnAnte}\ \isaconst{lvnKU}\ \isaconst{lvnKH}{\isacharparenright}{\kern0pt}\ {\isacharparenleft}{\kern0pt}\isaconst{sri{\isacharunderscore}{\kern0pt}tab{\isachardot}{\kern0pt}sgf{\isacharunderscore}{\kern0pt}gfix}\ {\isacharbraceleft}{\kern0pt}{\isadigit{1}}{\isadigit{0}}{\isacharcomma}{\kern0pt}\ {\isadigit{1}}{\isadigit{1}}{\isacharbraceright}{\kern0pt}\ \isaconst{lvnAr}{\isacharparenright}{\kern0pt}\ {\isacharparenleft}{\kern0pt}{\isasymlambda}{\isacharunderscore}{\kern0pt}\ {\isacharunderscore}{\kern0pt}{\isachardot}{\kern0pt}\ {\isacharbrackleft}{\kern0pt}{\isacharbrackright}{\kern0pt}{\isacharparenright}{\kern0pt}{\isacharparenright}{\kern0pt}\ \isavar{{\isasymDelta}}\ {\isacharparenleft}{\kern0pt}\isaconst{tc{\isadigit{0}}{\isacharunderscore}{\kern0pt}Set}\ \isavar{y}{\isacharparenright}{\kern0pt}}%
}%
\SNIP{SIGA-Paper-Statements:thm:tc0-V-lane-0}{%
\isakeywordONE{thm}\isamarkupfalse%
\ tc{\isadigit{0}}{\isacharunderscore}{\kern0pt}V{\isacharunderscore}{\kern0pt}lane%
\isanewline%
}%
\SNIP{SIGA-Paper-Statements:thm:tc0-V-lane-1}{%
\isa{{\isasymlbrakk}\isaconst{wfcW}\ {\isacharparenleft}{\kern0pt}\isaconst{wftx}\ {\isacharbraceleft}{\kern0pt}{\isadigit{1}}{\isadigit{0}}{\isacharcomma}{\kern0pt}\ {\isadigit{1}}{\isadigit{1}}{\isacharbraceright}{\kern0pt}{\isacharparenright}{\kern0pt}\ \isavar{{\isasymGamma}}{\isacharsemicolon}{\kern0pt}\ \isaconst{wft}\ \isavar{u}{\isacharsemicolon}{\kern0pt}\ \isaconst{prf{\isacharunderscore}{\kern0pt}derives{\isachardot}{\kern0pt}entails}\ {\isacharparenleft}{\kern0pt}\isaconst{sri{\isacharunderscore}{\kern0pt}host{\isachardot}{\kern0pt}sri{\isacharunderscore}{\kern0pt}derives}\ {\isacharbraceleft}{\kern0pt}{\isadigit{1}}{\isadigit{0}}{\isacharcomma}{\kern0pt}\ {\isadigit{1}}{\isadigit{1}}{\isacharbraceright}{\kern0pt}\ \isaconst{lvnAr}\ {\isacharparenleft}{\kern0pt}\isaconst{lvnAnte}\ \isaconst{lvnKU}\ \isaconst{lvnKH}{\isacharparenright}{\kern0pt}\ {\isacharparenleft}{\kern0pt}\isaconst{sri{\isacharunderscore}{\kern0pt}tab{\isachardot}{\kern0pt}sgf{\isacharunderscore}{\kern0pt}gfix}\ {\isacharbraceleft}{\kern0pt}{\isadigit{1}}{\isadigit{0}}{\isacharcomma}{\kern0pt}\ {\isadigit{1}}{\isadigit{1}}{\isacharbraceright}{\kern0pt}\ \isaconst{lvnAr}{\isacharparenright}{\kern0pt}\ {\isacharparenleft}{\kern0pt}{\isasymlambda}{\isacharunderscore}{\kern0pt}\ {\isacharunderscore}{\kern0pt}{\isachardot}{\kern0pt}\ {\isacharbrackleft}{\kern0pt}{\isacharbrackright}{\kern0pt}{\isacharparenright}{\kern0pt}{\isacharparenright}{\kern0pt}\ \isavar{{\isasymGamma}}\ {\isacharparenleft}{\kern0pt}\isavar{u}\ \isactrlbold N{\isacharparenright}{\kern0pt}{\isasymrbrakk}\ {\isasymLongrightarrow}\ \isaconst{prf{\isacharunderscore}{\kern0pt}derives{\isachardot}{\kern0pt}entails}\ {\isacharparenleft}{\kern0pt}\isaconst{sri{\isacharunderscore}{\kern0pt}host{\isachardot}{\kern0pt}sri{\isacharunderscore}{\kern0pt}derives}\ {\isacharbraceleft}{\kern0pt}{\isadigit{1}}{\isadigit{0}}{\isacharcomma}{\kern0pt}\ {\isadigit{1}}{\isadigit{1}}{\isacharbraceright}{\kern0pt}\ \isaconst{lvnAr}\ {\isacharparenleft}{\kern0pt}\isaconst{lvnAnte}\ \isaconst{lvnKU}\ \isaconst{lvnKH}{\isacharparenright}{\kern0pt}\ {\isacharparenleft}{\kern0pt}\isaconst{sri{\isacharunderscore}{\kern0pt}tab{\isachardot}{\kern0pt}sgf{\isacharunderscore}{\kern0pt}gfix}\ {\isacharbraceleft}{\kern0pt}{\isadigit{1}}{\isadigit{0}}{\isacharcomma}{\kern0pt}\ {\isadigit{1}}{\isadigit{1}}{\isacharbraceright}{\kern0pt}\ \isaconst{lvnAr}{\isacharparenright}{\kern0pt}\ {\isacharparenleft}{\kern0pt}{\isasymlambda}{\isacharunderscore}{\kern0pt}\ {\isacharunderscore}{\kern0pt}{\isachardot}{\kern0pt}\ {\isacharbrackleft}{\kern0pt}{\isacharbrackright}{\kern0pt}{\isacharparenright}{\kern0pt}{\isacharparenright}{\kern0pt}\ \isavar{{\isasymGamma}}\ {\isacharparenleft}{\kern0pt}\isaconst{tc{\isadigit{0}}{\isacharunderscore}{\kern0pt}Set}\ {\isacharparenleft}{\kern0pt}\isaconst{tc{\isadigit{0}}{\isacharunderscore}{\kern0pt}tc}\ \isavar{u}\ \isaconst{tc{\isadigit{0}}{\isacharunderscore}{\kern0pt}cS}{\isacharparenright}{\kern0pt}{\isacharparenright}{\kern0pt}}%
}%
\SNIP{SIGA-Paper-Statements:thm:tc0-V-found-0}{%
\isakeywordONE{thm}\isamarkupfalse%
\ tc{\isadigit{0}}{\isacharunderscore}{\kern0pt}V{\isacharunderscore}{\kern0pt}found%
\isanewline%
}%
\SNIP{SIGA-Paper-Statements:thm:tc0-V-found-1}{%
\isa{{\isasymlbrakk}\isaconst{wfcW}\ {\isacharparenleft}{\kern0pt}\isaconst{wftx}\ {\isacharbraceleft}{\kern0pt}{\isadigit{1}}{\isadigit{0}}{\isacharcomma}{\kern0pt}\ {\isadigit{1}}{\isadigit{1}}{\isacharbraceright}{\kern0pt}{\isacharparenright}{\kern0pt}\ \isavar{{\isasymGamma}}{\isacharsemicolon}{\kern0pt}\ \isaconst{wft}\ \isavar{u}{\isacharsemicolon}{\kern0pt}\ \isaconst{prf{\isacharunderscore}{\kern0pt}derives{\isachardot}{\kern0pt}entails}\ {\isacharparenleft}{\kern0pt}\isaconst{sri{\isacharunderscore}{\kern0pt}host{\isachardot}{\kern0pt}sri{\isacharunderscore}{\kern0pt}derives}\ {\isacharbraceleft}{\kern0pt}{\isadigit{1}}{\isadigit{0}}{\isacharcomma}{\kern0pt}\ {\isadigit{1}}{\isadigit{1}}{\isacharbraceright}{\kern0pt}\ \isaconst{lvnAr}\ {\isacharparenleft}{\kern0pt}\isaconst{lvnAnte}\ \isaconst{lvnKU}\ \isaconst{lvnKH}{\isacharparenright}{\kern0pt}\ {\isacharparenleft}{\kern0pt}\isaconst{sri{\isacharunderscore}{\kern0pt}tab{\isachardot}{\kern0pt}sgf{\isacharunderscore}{\kern0pt}gfix}\ {\isacharbraceleft}{\kern0pt}{\isadigit{1}}{\isadigit{0}}{\isacharcomma}{\kern0pt}\ {\isadigit{1}}{\isadigit{1}}{\isacharbraceright}{\kern0pt}\ \isaconst{lvnAr}{\isacharparenright}{\kern0pt}\ {\isacharparenleft}{\kern0pt}{\isasymlambda}{\isacharunderscore}{\kern0pt}\ {\isacharunderscore}{\kern0pt}{\isachardot}{\kern0pt}\ {\isacharbrackleft}{\kern0pt}{\isacharbrackright}{\kern0pt}{\isacharparenright}{\kern0pt}{\isacharparenright}{\kern0pt}\ \isavar{{\isasymGamma}}\ {\isacharparenleft}{\kern0pt}\isavar{u}\ \isactrlbold N{\isacharparenright}{\kern0pt}{\isasymrbrakk}\ {\isasymLongrightarrow}\ \isaconst{prf{\isacharunderscore}{\kern0pt}derives{\isachardot}{\kern0pt}entails}\ {\isacharparenleft}{\kern0pt}\isaconst{sri{\isacharunderscore}{\kern0pt}host{\isachardot}{\kern0pt}sri{\isacharunderscore}{\kern0pt}derives}\ {\isacharbraceleft}{\kern0pt}{\isadigit{1}}{\isadigit{0}}{\isacharcomma}{\kern0pt}\ {\isadigit{1}}{\isadigit{1}}{\isacharbraceright}{\kern0pt}\ \isaconst{lvnAr}\ {\isacharparenleft}{\kern0pt}\isaconst{lvnAnte}\ \isaconst{lvnKU}\ \isaconst{lvnKH}{\isacharparenright}{\kern0pt}\ {\isacharparenleft}{\kern0pt}\isaconst{sri{\isacharunderscore}{\kern0pt}tab{\isachardot}{\kern0pt}sgf{\isacharunderscore}{\kern0pt}gfix}\ {\isacharbraceleft}{\kern0pt}{\isadigit{1}}{\isadigit{0}}{\isacharcomma}{\kern0pt}\ {\isadigit{1}}{\isadigit{1}}{\isacharbraceright}{\kern0pt}\ \isaconst{lvnAr}{\isacharparenright}{\kern0pt}\ {\isacharparenleft}{\kern0pt}{\isasymlambda}{\isacharunderscore}{\kern0pt}\ {\isacharunderscore}{\kern0pt}{\isachardot}{\kern0pt}\ {\isacharbrackleft}{\kern0pt}{\isacharbrackright}{\kern0pt}{\isacharparenright}{\kern0pt}{\isacharparenright}{\kern0pt}\ \isavar{{\isasymGamma}}\ {\isacharparenleft}{\kern0pt}\isaconst{sri{\isacharunderscore}{\kern0pt}tab{\isachardot}{\kern0pt}sri{\isacharunderscore}{\kern0pt}F}\ {\isadigit{1}}{\isadigit{0}}\ {\isacharbrackleft}{\kern0pt}\isavar{u}{\isacharcomma}{\kern0pt}\ \isaconst{tc{\isadigit{0}}{\isacharunderscore}{\kern0pt}W}\ \isaconst{tc{\isadigit{0}}{\isacharunderscore}{\kern0pt}cS}\ {\isacharparenleft}{\kern0pt}\isaconst{tc{\isadigit{0}}{\isacharunderscore}{\kern0pt}tc}\ \isavar{u}\ \isaconst{tc{\isadigit{0}}{\isacharunderscore}{\kern0pt}cS}{\isacharparenright}{\kern0pt}{\isacharbrackright}{\kern0pt}\ \isaconst{tc{\isadigit{0}}{\isacharunderscore}{\kern0pt}bot}{\isacharparenright}{\kern0pt}}%
}%
\SNIP{SIGA-Paper-Statements:context:lvg+7-0}{%
\isakeywordONE{context}\isamarkupfalse%
\ lvg%
}%
\SNIP{SIGA-Paper-Statements:thm:tc0-tout-setg-0}{%
\isakeywordONE{thm}\isamarkupfalse%
\ tc{\isadigit{0}}{\isacharunderscore}{\kern0pt}tout{\isacharunderscore}{\kern0pt}setg%
\isanewline%
}%
\SNIP{SIGA-Paper-Statements:thm:tc0-tout-setg-1}{%
\isa{{\isasymlbrakk}\isaconst{wfcW}\ {\isacharparenleft}{\kern0pt}\isaconst{wftx}\ {\isacharbraceleft}{\kern0pt}{\isadigit{1}}{\isadigit{0}}{\isacharcomma}{\kern0pt}\ {\isadigit{1}}{\isadigit{1}}{\isacharbraceright}{\kern0pt}{\isacharparenright}{\kern0pt}\ \isavar{{\isasymDelta}}{\isacharsemicolon}{\kern0pt}\ \isaconst{wft}\ \isavar{u}{\isacharsemicolon}{\kern0pt}\ \isaconst{wft}\ \isavar{y}{\isacharsemicolon}{\kern0pt}\ \isaconst{prf{\isacharunderscore}{\kern0pt}derives{\isachardot}{\kern0pt}entails}\ {\isacharparenleft}{\kern0pt}\isaconst{sri{\isacharunderscore}{\kern0pt}host{\isachardot}{\kern0pt}sri{\isacharunderscore}{\kern0pt}derives}\ {\isacharbraceleft}{\kern0pt}{\isadigit{1}}{\isadigit{0}}{\isacharcomma}{\kern0pt}\ {\isadigit{1}}{\isadigit{1}}{\isacharbraceright}{\kern0pt}\ \isaconst{lvnAr}\ {\isacharparenleft}{\kern0pt}\isaconst{lvgAnte}\ \isafree{Rv}\ {\isacharparenleft}{\kern0pt}\isaconst{lvgKU}\ \isafree{Rv}{\isacharparenright}{\kern0pt}\ {\isacharparenleft}{\kern0pt}\isaconst{lvgKH}\ \isafree{Rv}{\isacharparenright}{\kern0pt}{\isacharparenright}{\kern0pt}\ {\isacharparenleft}{\kern0pt}\isaconst{sri{\isacharunderscore}{\kern0pt}tab{\isachardot}{\kern0pt}sgf{\isacharunderscore}{\kern0pt}gfix}\ {\isacharbraceleft}{\kern0pt}{\isadigit{1}}{\isadigit{0}}{\isacharcomma}{\kern0pt}\ {\isadigit{1}}{\isadigit{1}}{\isacharbraceright}{\kern0pt}\ \isaconst{lvnAr}{\isacharparenright}{\kern0pt}\ {\isacharparenleft}{\kern0pt}{\isasymlambda}{\isacharunderscore}{\kern0pt}\ {\isacharunderscore}{\kern0pt}{\isachardot}{\kern0pt}\ {\isacharbrackleft}{\kern0pt}{\isacharbrackright}{\kern0pt}{\isacharparenright}{\kern0pt}{\isacharparenright}{\kern0pt}\ \isavar{{\isasymDelta}}\ {\isacharparenleft}{\kern0pt}\isavar{y}\ \isactrlbold N{\isacharparenright}{\kern0pt}{\isacharsemicolon}{\kern0pt}\ \isaconst{prf{\isacharunderscore}{\kern0pt}derives{\isachardot}{\kern0pt}entails}\ {\isacharparenleft}{\kern0pt}\isaconst{sri{\isacharunderscore}{\kern0pt}host{\isachardot}{\kern0pt}sri{\isacharunderscore}{\kern0pt}derives}\ {\isacharbraceleft}{\kern0pt}{\isadigit{1}}{\isadigit{0}}{\isacharcomma}{\kern0pt}\ {\isadigit{1}}{\isadigit{1}}{\isacharbraceright}{\kern0pt}\ \isaconst{lvnAr}\ {\isacharparenleft}{\kern0pt}\isaconst{lvgAnte}\ \isafree{Rv}\ {\isacharparenleft}{\kern0pt}\isaconst{lvgKU}\ \isafree{Rv}{\isacharparenright}{\kern0pt}\ {\isacharparenleft}{\kern0pt}\isaconst{lvgKH}\ \isafree{Rv}{\isacharparenright}{\kern0pt}{\isacharparenright}{\kern0pt}\ {\isacharparenleft}{\kern0pt}\isaconst{sri{\isacharunderscore}{\kern0pt}tab{\isachardot}{\kern0pt}sgf{\isacharunderscore}{\kern0pt}gfix}\ {\isacharbraceleft}{\kern0pt}{\isadigit{1}}{\isadigit{0}}{\isacharcomma}{\kern0pt}\ {\isadigit{1}}{\isadigit{1}}{\isacharbraceright}{\kern0pt}\ \isaconst{lvnAr}{\isacharparenright}{\kern0pt}\ {\isacharparenleft}{\kern0pt}{\isasymlambda}{\isacharunderscore}{\kern0pt}\ {\isacharunderscore}{\kern0pt}{\isachardot}{\kern0pt}\ {\isacharbrackleft}{\kern0pt}{\isacharbrackright}{\kern0pt}{\isacharparenright}{\kern0pt}{\isacharparenright}{\kern0pt}\ \isavar{{\isasymDelta}}\ {\isacharparenleft}{\kern0pt}\isaconst{lvgTO}\ \isafree{Rv}\ {\isacharparenleft}{\kern0pt}\isaconst{lvgKU}\ \isafree{Rv}{\isacharparenright}{\kern0pt}\ {\isacharparenleft}{\kern0pt}\isaconst{lvgKH}\ \isafree{Rv}{\isacharparenright}{\kern0pt}\ \isavar{u}\ \isactrlbold {\isasymcdot}\ \isaconst{trP}\ \isactrlbold {\isadigit{0}}\ {\isacharparenleft}{\kern0pt}\isaconst{mkAppS}\ {\isacharparenleft}{\kern0pt}\isactrlbold n{\isasymlbrace}\isaconst{trmGfix}\ \isaconst{tc{\isadigit{0}}{\isacharunderscore}{\kern0pt}Phi{\isadigit{0}}}{\isasymrbrace}{\isacharparenright}{\kern0pt}\ {\isacharparenleft}{\kern0pt}\isaconst{trNumC}\ \isavar{y}{\isacharparenright}{\kern0pt}{\isacharparenright}{\kern0pt}\ {\isacharparenleft}{\kern0pt}\isactrlbold n\isaconst{Suc}\ {\isadigit{0}}{\isacharparenright}{\kern0pt}{\isacharparenright}{\kern0pt}{\isasymrbrakk}\ {\isasymLongrightarrow}\ \isaconst{prf{\isacharunderscore}{\kern0pt}derives{\isachardot}{\kern0pt}entails}\ {\isacharparenleft}{\kern0pt}\isaconst{sri{\isacharunderscore}{\kern0pt}host{\isachardot}{\kern0pt}sri{\isacharunderscore}{\kern0pt}derives}\ {\isacharbraceleft}{\kern0pt}{\isadigit{1}}{\isadigit{0}}{\isacharcomma}{\kern0pt}\ {\isadigit{1}}{\isadigit{1}}{\isacharbraceright}{\kern0pt}\ \isaconst{lvnAr}\ {\isacharparenleft}{\kern0pt}\isaconst{lvgAnte}\ \isafree{Rv}\ {\isacharparenleft}{\kern0pt}\isaconst{lvgKU}\ \isafree{Rv}{\isacharparenright}{\kern0pt}\ {\isacharparenleft}{\kern0pt}\isaconst{lvgKH}\ \isafree{Rv}{\isacharparenright}{\kern0pt}{\isacharparenright}{\kern0pt}\ {\isacharparenleft}{\kern0pt}\isaconst{sri{\isacharunderscore}{\kern0pt}tab{\isachardot}{\kern0pt}sgf{\isacharunderscore}{\kern0pt}gfix}\ {\isacharbraceleft}{\kern0pt}{\isadigit{1}}{\isadigit{0}}{\isacharcomma}{\kern0pt}\ {\isadigit{1}}{\isadigit{1}}{\isacharbraceright}{\kern0pt}\ \isaconst{lvnAr}{\isacharparenright}{\kern0pt}\ {\isacharparenleft}{\kern0pt}{\isasymlambda}{\isacharunderscore}{\kern0pt}\ {\isacharunderscore}{\kern0pt}{\isachardot}{\kern0pt}\ {\isacharbrackleft}{\kern0pt}{\isacharbrackright}{\kern0pt}{\isacharparenright}{\kern0pt}{\isacharparenright}{\kern0pt}\ \isavar{{\isasymDelta}}\ {\isacharparenleft}{\kern0pt}\isaconst{tc{\isadigit{0}}{\isacharunderscore}{\kern0pt}Set}\ \isavar{y}{\isacharparenright}{\kern0pt}}%
}%
\SNIP{SIGA-Paper-Statements:thm:tc0-V-mem-setg-0}{%
\isakeywordONE{thm}\isamarkupfalse%
\ tc{\isadigit{0}}{\isacharunderscore}{\kern0pt}V{\isacharunderscore}{\kern0pt}mem{\isacharunderscore}{\kern0pt}setg%
\isanewline%
}%
\SNIP{SIGA-Paper-Statements:thm:tc0-V-mem-setg-1}{%
\isa{{\isasymlbrakk}\isaconst{wfcW}\ {\isacharparenleft}{\kern0pt}\isaconst{wftx}\ {\isacharbraceleft}{\kern0pt}{\isadigit{1}}{\isadigit{0}}{\isacharcomma}{\kern0pt}\ {\isadigit{1}}{\isadigit{1}}{\isacharbraceright}{\kern0pt}{\isacharparenright}{\kern0pt}\ \isavar{{\isasymDelta}}{\isacharsemicolon}{\kern0pt}\ \isaconst{wft}\ \isavar{u}{\isacharsemicolon}{\kern0pt}\ \isaconst{wft}\ \isavar{y}{\isacharsemicolon}{\kern0pt}\ \isaconst{prf{\isacharunderscore}{\kern0pt}derives{\isachardot}{\kern0pt}entails}\ {\isacharparenleft}{\kern0pt}\isaconst{sri{\isacharunderscore}{\kern0pt}host{\isachardot}{\kern0pt}sri{\isacharunderscore}{\kern0pt}derives}\ {\isacharbraceleft}{\kern0pt}{\isadigit{1}}{\isadigit{0}}{\isacharcomma}{\kern0pt}\ {\isadigit{1}}{\isadigit{1}}{\isacharbraceright}{\kern0pt}\ \isaconst{lvnAr}\ {\isacharparenleft}{\kern0pt}\isaconst{lvgAnte}\ \isafree{Rv}\ {\isacharparenleft}{\kern0pt}\isaconst{lvgKU}\ \isafree{Rv}{\isacharparenright}{\kern0pt}\ {\isacharparenleft}{\kern0pt}\isaconst{lvgKH}\ \isafree{Rv}{\isacharparenright}{\kern0pt}{\isacharparenright}{\kern0pt}\ {\isacharparenleft}{\kern0pt}\isaconst{sri{\isacharunderscore}{\kern0pt}tab{\isachardot}{\kern0pt}sgf{\isacharunderscore}{\kern0pt}gfix}\ {\isacharbraceleft}{\kern0pt}{\isadigit{1}}{\isadigit{0}}{\isacharcomma}{\kern0pt}\ {\isadigit{1}}{\isadigit{1}}{\isacharbraceright}{\kern0pt}\ \isaconst{lvnAr}{\isacharparenright}{\kern0pt}\ {\isacharparenleft}{\kern0pt}{\isasymlambda}{\isacharunderscore}{\kern0pt}\ {\isacharunderscore}{\kern0pt}{\isachardot}{\kern0pt}\ {\isacharbrackleft}{\kern0pt}{\isacharbrackright}{\kern0pt}{\isacharparenright}{\kern0pt}{\isacharparenright}{\kern0pt}\ \isavar{{\isasymDelta}}\ {\isacharparenleft}{\kern0pt}\isavar{y}\ \isactrlbold N{\isacharparenright}{\kern0pt}{\isacharsemicolon}{\kern0pt}\ \isaconst{prf{\isacharunderscore}{\kern0pt}derives{\isachardot}{\kern0pt}entails}\ {\isacharparenleft}{\kern0pt}\isaconst{sri{\isacharunderscore}{\kern0pt}host{\isachardot}{\kern0pt}sri{\isacharunderscore}{\kern0pt}derives}\ {\isacharbraceleft}{\kern0pt}{\isadigit{1}}{\isadigit{0}}{\isacharcomma}{\kern0pt}\ {\isadigit{1}}{\isadigit{1}}{\isacharbraceright}{\kern0pt}\ \isaconst{lvnAr}\ {\isacharparenleft}{\kern0pt}\isaconst{lvgAnte}\ \isafree{Rv}\ {\isacharparenleft}{\kern0pt}\isaconst{lvgKU}\ \isafree{Rv}{\isacharparenright}{\kern0pt}\ {\isacharparenleft}{\kern0pt}\isaconst{lvgKH}\ \isafree{Rv}{\isacharparenright}{\kern0pt}{\isacharparenright}{\kern0pt}\ {\isacharparenleft}{\kern0pt}\isaconst{sri{\isacharunderscore}{\kern0pt}tab{\isachardot}{\kern0pt}sgf{\isacharunderscore}{\kern0pt}gfix}\ {\isacharbraceleft}{\kern0pt}{\isadigit{1}}{\isadigit{0}}{\isacharcomma}{\kern0pt}\ {\isadigit{1}}{\isadigit{1}}{\isacharbraceright}{\kern0pt}\ \isaconst{lvnAr}{\isacharparenright}{\kern0pt}\ {\isacharparenleft}{\kern0pt}{\isasymlambda}{\isacharunderscore}{\kern0pt}\ {\isacharunderscore}{\kern0pt}{\isachardot}{\kern0pt}\ {\isacharbrackleft}{\kern0pt}{\isacharbrackright}{\kern0pt}{\isacharparenright}{\kern0pt}{\isacharparenright}{\kern0pt}\ \isavar{{\isasymDelta}}\ {\isacharparenleft}{\kern0pt}\isaconst{lvgAnte}\ \isafree{Rv}\ {\isacharparenleft}{\kern0pt}\isaconst{lvgKU}\ \isafree{Rv}{\isacharparenright}{\kern0pt}\ {\isacharparenleft}{\kern0pt}\isaconst{lvgKH}\ \isafree{Rv}{\isacharparenright}{\kern0pt}\ {\isadigit{1}}{\isadigit{0}}\ {\isacharbrackleft}{\kern0pt}\isavar{u}{\isacharcomma}{\kern0pt}\ \isaconst{tc{\isadigit{0}}{\isacharunderscore}{\kern0pt}W}\ \isaconst{tc{\isadigit{0}}{\isacharunderscore}{\kern0pt}cS}\ \isavar{y}{\isacharbrackright}{\kern0pt}{\isacharparenright}{\kern0pt}{\isasymrbrakk}\ {\isasymLongrightarrow}\ \isaconst{prf{\isacharunderscore}{\kern0pt}derives{\isachardot}{\kern0pt}entails}\ {\isacharparenleft}{\kern0pt}\isaconst{sri{\isacharunderscore}{\kern0pt}host{\isachardot}{\kern0pt}sri{\isacharunderscore}{\kern0pt}derives}\ {\isacharbraceleft}{\kern0pt}{\isadigit{1}}{\isadigit{0}}{\isacharcomma}{\kern0pt}\ {\isadigit{1}}{\isadigit{1}}{\isacharbraceright}{\kern0pt}\ \isaconst{lvnAr}\ {\isacharparenleft}{\kern0pt}\isaconst{lvgAnte}\ \isafree{Rv}\ {\isacharparenleft}{\kern0pt}\isaconst{lvgKU}\ \isafree{Rv}{\isacharparenright}{\kern0pt}\ {\isacharparenleft}{\kern0pt}\isaconst{lvgKH}\ \isafree{Rv}{\isacharparenright}{\kern0pt}{\isacharparenright}{\kern0pt}\ {\isacharparenleft}{\kern0pt}\isaconst{sri{\isacharunderscore}{\kern0pt}tab{\isachardot}{\kern0pt}sgf{\isacharunderscore}{\kern0pt}gfix}\ {\isacharbraceleft}{\kern0pt}{\isadigit{1}}{\isadigit{0}}{\isacharcomma}{\kern0pt}\ {\isadigit{1}}{\isadigit{1}}{\isacharbraceright}{\kern0pt}\ \isaconst{lvnAr}{\isacharparenright}{\kern0pt}\ {\isacharparenleft}{\kern0pt}{\isasymlambda}{\isacharunderscore}{\kern0pt}\ {\isacharunderscore}{\kern0pt}{\isachardot}{\kern0pt}\ {\isacharbrackleft}{\kern0pt}{\isacharbrackright}{\kern0pt}{\isacharparenright}{\kern0pt}{\isacharparenright}{\kern0pt}\ \isavar{{\isasymDelta}}\ {\isacharparenleft}{\kern0pt}\isaconst{tc{\isadigit{0}}{\isacharunderscore}{\kern0pt}Set}\ \isavar{y}{\isacharparenright}{\kern0pt}}%
}%
\SNIP{SIGA-Paper-Statements:thm:tc0-V-laneg-0}{%
\isakeywordONE{thm}\isamarkupfalse%
\ tc{\isadigit{0}}{\isacharunderscore}{\kern0pt}V{\isacharunderscore}{\kern0pt}laneg%
\isanewline%
}%
\SNIP{SIGA-Paper-Statements:thm:tc0-V-laneg-1}{%
\isa{{\isasymlbrakk}\isaconst{wfcW}\ {\isacharparenleft}{\kern0pt}\isaconst{wftx}\ {\isacharbraceleft}{\kern0pt}{\isadigit{1}}{\isadigit{0}}{\isacharcomma}{\kern0pt}\ {\isadigit{1}}{\isadigit{1}}{\isacharbraceright}{\kern0pt}{\isacharparenright}{\kern0pt}\ \isavar{{\isasymGamma}}{\isacharsemicolon}{\kern0pt}\ \isaconst{wft}\ \isavar{u}{\isacharsemicolon}{\kern0pt}\ \isaconst{prf{\isacharunderscore}{\kern0pt}derives{\isachardot}{\kern0pt}entails}\ {\isacharparenleft}{\kern0pt}\isaconst{sri{\isacharunderscore}{\kern0pt}host{\isachardot}{\kern0pt}sri{\isacharunderscore}{\kern0pt}derives}\ {\isacharbraceleft}{\kern0pt}{\isadigit{1}}{\isadigit{0}}{\isacharcomma}{\kern0pt}\ {\isadigit{1}}{\isadigit{1}}{\isacharbraceright}{\kern0pt}\ \isaconst{lvnAr}\ {\isacharparenleft}{\kern0pt}\isaconst{lvgAnte}\ \isafree{Rv}\ {\isacharparenleft}{\kern0pt}\isaconst{lvgKU}\ \isafree{Rv}{\isacharparenright}{\kern0pt}\ {\isacharparenleft}{\kern0pt}\isaconst{lvgKH}\ \isafree{Rv}{\isacharparenright}{\kern0pt}{\isacharparenright}{\kern0pt}\ {\isacharparenleft}{\kern0pt}\isaconst{sri{\isacharunderscore}{\kern0pt}tab{\isachardot}{\kern0pt}sgf{\isacharunderscore}{\kern0pt}gfix}\ {\isacharbraceleft}{\kern0pt}{\isadigit{1}}{\isadigit{0}}{\isacharcomma}{\kern0pt}\ {\isadigit{1}}{\isadigit{1}}{\isacharbraceright}{\kern0pt}\ \isaconst{lvnAr}{\isacharparenright}{\kern0pt}\ {\isacharparenleft}{\kern0pt}{\isasymlambda}{\isacharunderscore}{\kern0pt}\ {\isacharunderscore}{\kern0pt}{\isachardot}{\kern0pt}\ {\isacharbrackleft}{\kern0pt}{\isacharbrackright}{\kern0pt}{\isacharparenright}{\kern0pt}{\isacharparenright}{\kern0pt}\ \isavar{{\isasymGamma}}\ {\isacharparenleft}{\kern0pt}\isavar{u}\ \isactrlbold N{\isacharparenright}{\kern0pt}{\isasymrbrakk}\ {\isasymLongrightarrow}\ \isaconst{prf{\isacharunderscore}{\kern0pt}derives{\isachardot}{\kern0pt}entails}\ {\isacharparenleft}{\kern0pt}\isaconst{sri{\isacharunderscore}{\kern0pt}host{\isachardot}{\kern0pt}sri{\isacharunderscore}{\kern0pt}derives}\ {\isacharbraceleft}{\kern0pt}{\isadigit{1}}{\isadigit{0}}{\isacharcomma}{\kern0pt}\ {\isadigit{1}}{\isadigit{1}}{\isacharbraceright}{\kern0pt}\ \isaconst{lvnAr}\ {\isacharparenleft}{\kern0pt}\isaconst{lvgAnte}\ \isafree{Rv}\ {\isacharparenleft}{\kern0pt}\isaconst{lvgKU}\ \isafree{Rv}{\isacharparenright}{\kern0pt}\ {\isacharparenleft}{\kern0pt}\isaconst{lvgKH}\ \isafree{Rv}{\isacharparenright}{\kern0pt}{\isacharparenright}{\kern0pt}\ {\isacharparenleft}{\kern0pt}\isaconst{sri{\isacharunderscore}{\kern0pt}tab{\isachardot}{\kern0pt}sgf{\isacharunderscore}{\kern0pt}gfix}\ {\isacharbraceleft}{\kern0pt}{\isadigit{1}}{\isadigit{0}}{\isacharcomma}{\kern0pt}\ {\isadigit{1}}{\isadigit{1}}{\isacharbraceright}{\kern0pt}\ \isaconst{lvnAr}{\isacharparenright}{\kern0pt}\ {\isacharparenleft}{\kern0pt}{\isasymlambda}{\isacharunderscore}{\kern0pt}\ {\isacharunderscore}{\kern0pt}{\isachardot}{\kern0pt}\ {\isacharbrackleft}{\kern0pt}{\isacharbrackright}{\kern0pt}{\isacharparenright}{\kern0pt}{\isacharparenright}{\kern0pt}\ \isavar{{\isasymGamma}}\ {\isacharparenleft}{\kern0pt}\isaconst{tc{\isadigit{0}}{\isacharunderscore}{\kern0pt}Set}\ {\isacharparenleft}{\kern0pt}\isaconst{tc{\isadigit{0}}{\isacharunderscore}{\kern0pt}tc}\ \isavar{u}\ \isaconst{tc{\isadigit{0}}{\isacharunderscore}{\kern0pt}cS}{\isacharparenright}{\kern0pt}{\isacharparenright}{\kern0pt}}%
}%
\SNIP{SIGA-Paper-Statements:thm:tc0-V-foundg-0}{%
\isakeywordONE{thm}\isamarkupfalse%
\ tc{\isadigit{0}}{\isacharunderscore}{\kern0pt}V{\isacharunderscore}{\kern0pt}foundg%
\isanewline%
}%
\SNIP{SIGA-Paper-Statements:thm:tc0-V-foundg-1}{%
\isa{{\isasymlbrakk}\isaconst{wfcW}\ {\isacharparenleft}{\kern0pt}\isaconst{wftx}\ {\isacharbraceleft}{\kern0pt}{\isadigit{1}}{\isadigit{0}}{\isacharcomma}{\kern0pt}\ {\isadigit{1}}{\isadigit{1}}{\isacharbraceright}{\kern0pt}{\isacharparenright}{\kern0pt}\ \isavar{{\isasymGamma}}{\isacharsemicolon}{\kern0pt}\ \isaconst{wft}\ \isavar{u}{\isacharsemicolon}{\kern0pt}\ \isaconst{prf{\isacharunderscore}{\kern0pt}derives{\isachardot}{\kern0pt}entails}\ {\isacharparenleft}{\kern0pt}\isaconst{sri{\isacharunderscore}{\kern0pt}host{\isachardot}{\kern0pt}sri{\isacharunderscore}{\kern0pt}derives}\ {\isacharbraceleft}{\kern0pt}{\isadigit{1}}{\isadigit{0}}{\isacharcomma}{\kern0pt}\ {\isadigit{1}}{\isadigit{1}}{\isacharbraceright}{\kern0pt}\ \isaconst{lvnAr}\ {\isacharparenleft}{\kern0pt}\isaconst{lvgAnte}\ \isafree{Rv}\ {\isacharparenleft}{\kern0pt}\isaconst{lvgKU}\ \isafree{Rv}{\isacharparenright}{\kern0pt}\ {\isacharparenleft}{\kern0pt}\isaconst{lvgKH}\ \isafree{Rv}{\isacharparenright}{\kern0pt}{\isacharparenright}{\kern0pt}\ {\isacharparenleft}{\kern0pt}\isaconst{sri{\isacharunderscore}{\kern0pt}tab{\isachardot}{\kern0pt}sgf{\isacharunderscore}{\kern0pt}gfix}\ {\isacharbraceleft}{\kern0pt}{\isadigit{1}}{\isadigit{0}}{\isacharcomma}{\kern0pt}\ {\isadigit{1}}{\isadigit{1}}{\isacharbraceright}{\kern0pt}\ \isaconst{lvnAr}{\isacharparenright}{\kern0pt}\ {\isacharparenleft}{\kern0pt}{\isasymlambda}{\isacharunderscore}{\kern0pt}\ {\isacharunderscore}{\kern0pt}{\isachardot}{\kern0pt}\ {\isacharbrackleft}{\kern0pt}{\isacharbrackright}{\kern0pt}{\isacharparenright}{\kern0pt}{\isacharparenright}{\kern0pt}\ \isavar{{\isasymGamma}}\ {\isacharparenleft}{\kern0pt}\isavar{u}\ \isactrlbold N{\isacharparenright}{\kern0pt}{\isasymrbrakk}\ {\isasymLongrightarrow}\ \isaconst{prf{\isacharunderscore}{\kern0pt}derives{\isachardot}{\kern0pt}entails}\ {\isacharparenleft}{\kern0pt}\isaconst{sri{\isacharunderscore}{\kern0pt}host{\isachardot}{\kern0pt}sri{\isacharunderscore}{\kern0pt}derives}\ {\isacharbraceleft}{\kern0pt}{\isadigit{1}}{\isadigit{0}}{\isacharcomma}{\kern0pt}\ {\isadigit{1}}{\isadigit{1}}{\isacharbraceright}{\kern0pt}\ \isaconst{lvnAr}\ {\isacharparenleft}{\kern0pt}\isaconst{lvgAnte}\ \isafree{Rv}\ {\isacharparenleft}{\kern0pt}\isaconst{lvgKU}\ \isafree{Rv}{\isacharparenright}{\kern0pt}\ {\isacharparenleft}{\kern0pt}\isaconst{lvgKH}\ \isafree{Rv}{\isacharparenright}{\kern0pt}{\isacharparenright}{\kern0pt}\ {\isacharparenleft}{\kern0pt}\isaconst{sri{\isacharunderscore}{\kern0pt}tab{\isachardot}{\kern0pt}sgf{\isacharunderscore}{\kern0pt}gfix}\ {\isacharbraceleft}{\kern0pt}{\isadigit{1}}{\isadigit{0}}{\isacharcomma}{\kern0pt}\ {\isadigit{1}}{\isadigit{1}}{\isacharbraceright}{\kern0pt}\ \isaconst{lvnAr}{\isacharparenright}{\kern0pt}\ {\isacharparenleft}{\kern0pt}{\isasymlambda}{\isacharunderscore}{\kern0pt}\ {\isacharunderscore}{\kern0pt}{\isachardot}{\kern0pt}\ {\isacharbrackleft}{\kern0pt}{\isacharbrackright}{\kern0pt}{\isacharparenright}{\kern0pt}{\isacharparenright}{\kern0pt}\ \isavar{{\isasymGamma}}\ {\isacharparenleft}{\kern0pt}\isaconst{sri{\isacharunderscore}{\kern0pt}tab{\isachardot}{\kern0pt}sri{\isacharunderscore}{\kern0pt}F}\ {\isadigit{1}}{\isadigit{0}}\ {\isacharbrackleft}{\kern0pt}\isavar{u}{\isacharcomma}{\kern0pt}\ \isaconst{tc{\isadigit{0}}{\isacharunderscore}{\kern0pt}W}\ \isaconst{tc{\isadigit{0}}{\isacharunderscore}{\kern0pt}cS}\ {\isacharparenleft}{\kern0pt}\isaconst{tc{\isadigit{0}}{\isacharunderscore}{\kern0pt}tc}\ \isavar{u}\ \isaconst{tc{\isadigit{0}}{\isacharunderscore}{\kern0pt}cS}{\isacharparenright}{\kern0pt}{\isacharbrackright}{\kern0pt}\ \isaconst{tc{\isadigit{0}}{\isacharunderscore}{\kern0pt}bot}{\isacharparenright}{\kern0pt}}%
}%
\SNIP{SIGA-Paper-Statements:context:rga+74-0}{%
\isakeywordONE{context}\isamarkupfalse%
\ rga%
}%
\SNIP{SIGA-Paper-Statements:thm:tcs-set-cnf-0}{%
\isakeywordONE{thm}\isamarkupfalse%
\ tcs{\isacharunderscore}{\kern0pt}set{\isacharunderscore}{\kern0pt}cnf%
\isanewline%
}%
\SNIP{SIGA-Paper-Statements:thm:tcs-set-cnf-1}{%
\isa{\isaconst{wfcW}\ {\isacharparenleft}{\kern0pt}\isaconst{wftx}\ {\isacharbraceleft}{\kern0pt}{\isadigit{1}}{\isadigit{0}}{\isacharcomma}{\kern0pt}\ {\isadigit{1}}{\isadigit{1}}{\isacharbraceright}{\kern0pt}{\isacharparenright}{\kern0pt}\ \isavar{{\isasymGamma}}\ {\isasymLongrightarrow}\ \isaconst{prf{\isacharunderscore}{\kern0pt}derives{\isachardot}{\kern0pt}entails}\ {\isacharparenleft}{\kern0pt}\isaconst{sri{\isacharunderscore}{\kern0pt}host{\isachardot}{\kern0pt}sri{\isacharunderscore}{\kern0pt}derives}\ {\isacharbraceleft}{\kern0pt}{\isadigit{1}}{\isadigit{0}}{\isacharcomma}{\kern0pt}\ {\isadigit{1}}{\isadigit{1}}{\isacharbraceright}{\kern0pt}\ \isaconst{lvnAr}\ {\isacharparenleft}{\kern0pt}\isaconst{lvgAnte}\ \isaconst{sri{\isacharunderscore}{\kern0pt}cnfR}\ {\isacharparenleft}{\kern0pt}\isaconst{lvgKU}\ \isaconst{sri{\isacharunderscore}{\kern0pt}cnfR}{\isacharparenright}{\kern0pt}\ {\isacharparenleft}{\kern0pt}\isaconst{lvgKH}\ \isaconst{sri{\isacharunderscore}{\kern0pt}cnfR}{\isacharparenright}{\kern0pt}{\isacharparenright}{\kern0pt}\ {\isacharparenleft}{\kern0pt}\isaconst{sri{\isacharunderscore}{\kern0pt}tab{\isachardot}{\kern0pt}sgf{\isacharunderscore}{\kern0pt}gfix}\ {\isacharbraceleft}{\kern0pt}{\isadigit{1}}{\isadigit{0}}{\isacharcomma}{\kern0pt}\ {\isadigit{1}}{\isadigit{1}}{\isacharbraceright}{\kern0pt}\ \isaconst{lvnAr}{\isacharparenright}{\kern0pt}\ {\isacharparenleft}{\kern0pt}{\isasymlambda}{\isacharunderscore}{\kern0pt}\ {\isacharunderscore}{\kern0pt}{\isachardot}{\kern0pt}\ {\isacharbrackleft}{\kern0pt}{\isacharbrackright}{\kern0pt}{\isacharparenright}{\kern0pt}{\isacharparenright}{\kern0pt}\ \isavar{{\isasymGamma}}\ {\isacharparenleft}{\kern0pt}\isaconst{tc{\isadigit{0}}{\isacharunderscore}{\kern0pt}Set}\ {\isacharparenleft}{\kern0pt}\isaconst{tc{\isadigit{0}}{\isacharunderscore}{\kern0pt}tc}\ {\isacharparenleft}{\kern0pt}\isactrlbold n\isavar{b}{\isacharparenright}{\kern0pt}\ \isaconst{tc{\isadigit{0}}{\isacharunderscore}{\kern0pt}cS}{\isacharparenright}{\kern0pt}{\isacharparenright}{\kern0pt}}%
}%
\SNIP{SIGA-Paper-Statements:thm:tcs-set-om-0}{%
\isakeywordONE{thm}\isamarkupfalse%
\ tcs{\isacharunderscore}{\kern0pt}set{\isacharunderscore}{\kern0pt}om%
\isanewline%
}%
\SNIP{SIGA-Paper-Statements:thm:tcs-set-om-1}{%
\isa{\isaconst{wfcW}\ {\isacharparenleft}{\kern0pt}\isaconst{wftx}\ {\isacharbraceleft}{\kern0pt}{\isadigit{1}}{\isadigit{0}}{\isacharcomma}{\kern0pt}\ {\isadigit{1}}{\isadigit{1}}{\isacharbraceright}{\kern0pt}{\isacharparenright}{\kern0pt}\ \isavar{{\isasymGamma}}\ {\isasymLongrightarrow}\ \isaconst{prf{\isacharunderscore}{\kern0pt}derives{\isachardot}{\kern0pt}entails}\ {\isacharparenleft}{\kern0pt}\isaconst{sri{\isacharunderscore}{\kern0pt}host{\isachardot}{\kern0pt}sri{\isacharunderscore}{\kern0pt}derives}\ {\isacharbraceleft}{\kern0pt}{\isadigit{1}}{\isadigit{0}}{\isacharcomma}{\kern0pt}\ {\isadigit{1}}{\isadigit{1}}{\isacharbraceright}{\kern0pt}\ \isaconst{lvnAr}\ {\isacharparenleft}{\kern0pt}\isaconst{lvgAnte}\ \isaconst{sri{\isacharunderscore}{\kern0pt}cnfR}\ {\isacharparenleft}{\kern0pt}\isaconst{lvgKU}\ \isaconst{sri{\isacharunderscore}{\kern0pt}cnfR}{\isacharparenright}{\kern0pt}\ {\isacharparenleft}{\kern0pt}\isaconst{lvgKH}\ \isaconst{sri{\isacharunderscore}{\kern0pt}cnfR}{\isacharparenright}{\kern0pt}{\isacharparenright}{\kern0pt}\ {\isacharparenleft}{\kern0pt}\isaconst{sri{\isacharunderscore}{\kern0pt}tab{\isachardot}{\kern0pt}sgf{\isacharunderscore}{\kern0pt}gfix}\ {\isacharbraceleft}{\kern0pt}{\isadigit{1}}{\isadigit{0}}{\isacharcomma}{\kern0pt}\ {\isadigit{1}}{\isadigit{1}}{\isacharbraceright}{\kern0pt}\ \isaconst{lvnAr}{\isacharparenright}{\kern0pt}\ {\isacharparenleft}{\kern0pt}{\isasymlambda}{\isacharunderscore}{\kern0pt}\ {\isacharunderscore}{\kern0pt}{\isachardot}{\kern0pt}\ {\isacharbrackleft}{\kern0pt}{\isacharbrackright}{\kern0pt}{\isacharparenright}{\kern0pt}{\isacharparenright}{\kern0pt}\ \isavar{{\isasymGamma}}\ {\isacharparenleft}{\kern0pt}\isaconst{tc{\isadigit{0}}{\isacharunderscore}{\kern0pt}Set}\ {\isacharparenleft}{\kern0pt}\isaconst{tc{\isadigit{0}}{\isacharunderscore}{\kern0pt}tc}\ {\isacharparenleft}{\kern0pt}\isactrlbold n\isaconst{veb{\isacharunderscore}{\kern0pt}code}\ {\isacharparenleft}{\kern0pt}\isaconst{VPhi}\ \isaconst{VZ}\ {\isacharparenleft}{\kern0pt}\isaconst{vfin}\ {\isadigit{1}}{\isacharparenright}{\kern0pt}\ \isaconst{VZ}{\isacharparenright}{\kern0pt}{\isacharparenright}{\kern0pt}\ \isaconst{tc{\isadigit{0}}{\isacharunderscore}{\kern0pt}cS}{\isacharparenright}{\kern0pt}{\isacharparenright}{\kern0pt}}%
}%
\SNIP{SIGA-Paper-Statements:thm:tcs-set-om1-0}{%
\isakeywordONE{thm}\isamarkupfalse%
\ tcs{\isacharunderscore}{\kern0pt}set{\isacharunderscore}{\kern0pt}om{\isadigit{1}}%
\isanewline%
}%
\SNIP{SIGA-Paper-Statements:thm:tcs-set-om1-1}{%
\isa{\isaconst{wfcW}\ {\isacharparenleft}{\kern0pt}\isaconst{wftx}\ {\isacharbraceleft}{\kern0pt}{\isadigit{1}}{\isadigit{0}}{\isacharcomma}{\kern0pt}\ {\isadigit{1}}{\isadigit{1}}{\isacharbraceright}{\kern0pt}{\isacharparenright}{\kern0pt}\ \isavar{{\isasymGamma}}\ {\isasymLongrightarrow}\ \isaconst{prf{\isacharunderscore}{\kern0pt}derives{\isachardot}{\kern0pt}entails}\ {\isacharparenleft}{\kern0pt}\isaconst{sri{\isacharunderscore}{\kern0pt}host{\isachardot}{\kern0pt}sri{\isacharunderscore}{\kern0pt}derives}\ {\isacharbraceleft}{\kern0pt}{\isadigit{1}}{\isadigit{0}}{\isacharcomma}{\kern0pt}\ {\isadigit{1}}{\isadigit{1}}{\isacharbraceright}{\kern0pt}\ \isaconst{lvnAr}\ {\isacharparenleft}{\kern0pt}\isaconst{lvgAnte}\ \isaconst{sri{\isacharunderscore}{\kern0pt}cnfR}\ {\isacharparenleft}{\kern0pt}\isaconst{lvgKU}\ \isaconst{sri{\isacharunderscore}{\kern0pt}cnfR}{\isacharparenright}{\kern0pt}\ {\isacharparenleft}{\kern0pt}\isaconst{lvgKH}\ \isaconst{sri{\isacharunderscore}{\kern0pt}cnfR}{\isacharparenright}{\kern0pt}{\isacharparenright}{\kern0pt}\ {\isacharparenleft}{\kern0pt}\isaconst{sri{\isacharunderscore}{\kern0pt}tab{\isachardot}{\kern0pt}sgf{\isacharunderscore}{\kern0pt}gfix}\ {\isacharbraceleft}{\kern0pt}{\isadigit{1}}{\isadigit{0}}{\isacharcomma}{\kern0pt}\ {\isadigit{1}}{\isadigit{1}}{\isacharbraceright}{\kern0pt}\ \isaconst{lvnAr}{\isacharparenright}{\kern0pt}\ {\isacharparenleft}{\kern0pt}{\isasymlambda}{\isacharunderscore}{\kern0pt}\ {\isacharunderscore}{\kern0pt}{\isachardot}{\kern0pt}\ {\isacharbrackleft}{\kern0pt}{\isacharbrackright}{\kern0pt}{\isacharparenright}{\kern0pt}{\isacharparenright}{\kern0pt}\ \isavar{{\isasymGamma}}\ {\isacharparenleft}{\kern0pt}\isaconst{tc{\isadigit{0}}{\isacharunderscore}{\kern0pt}Set}\ {\isacharparenleft}{\kern0pt}\isaconst{tc{\isadigit{0}}{\isacharunderscore}{\kern0pt}tc}\ {\isacharparenleft}{\kern0pt}\isactrlbold n\isaconst{veb{\isacharunderscore}{\kern0pt}code}\ {\isacharparenleft}{\kern0pt}\isaconst{VPhi}\ \isaconst{VZ}\ {\isacharparenleft}{\kern0pt}\isaconst{vfin}\ {\isadigit{1}}{\isacharparenright}{\kern0pt}\ {\isacharparenleft}{\kern0pt}\isaconst{vfin}\ {\isadigit{1}}{\isacharparenright}{\kern0pt}{\isacharparenright}{\kern0pt}{\isacharparenright}{\kern0pt}\ \isaconst{tc{\isadigit{0}}{\isacharunderscore}{\kern0pt}cS}{\isacharparenright}{\kern0pt}{\isacharparenright}{\kern0pt}}%
}%
\SNIP{SIGA-Paper-Statements:thm:tcs-found-om-0}{%
\isakeywordONE{thm}\isamarkupfalse%
\ tcs{\isacharunderscore}{\kern0pt}found{\isacharunderscore}{\kern0pt}om%
\isanewline%
}%
\SNIP{SIGA-Paper-Statements:thm:tcs-found-om-1}{%
\isa{\isaconst{wfcW}\ {\isacharparenleft}{\kern0pt}\isaconst{wftx}\ {\isacharbraceleft}{\kern0pt}{\isadigit{1}}{\isadigit{0}}{\isacharcomma}{\kern0pt}\ {\isadigit{1}}{\isadigit{1}}{\isacharbraceright}{\kern0pt}{\isacharparenright}{\kern0pt}\ \isavar{{\isasymGamma}}\ {\isasymLongrightarrow}\ \isaconst{prf{\isacharunderscore}{\kern0pt}derives{\isachardot}{\kern0pt}entails}\ {\isacharparenleft}{\kern0pt}\isaconst{sri{\isacharunderscore}{\kern0pt}host{\isachardot}{\kern0pt}sri{\isacharunderscore}{\kern0pt}derives}\ {\isacharbraceleft}{\kern0pt}{\isadigit{1}}{\isadigit{0}}{\isacharcomma}{\kern0pt}\ {\isadigit{1}}{\isadigit{1}}{\isacharbraceright}{\kern0pt}\ \isaconst{lvnAr}\ {\isacharparenleft}{\kern0pt}\isaconst{lvgAnte}\ \isaconst{sri{\isacharunderscore}{\kern0pt}cnfR}\ {\isacharparenleft}{\kern0pt}\isaconst{lvgKU}\ \isaconst{sri{\isacharunderscore}{\kern0pt}cnfR}{\isacharparenright}{\kern0pt}\ {\isacharparenleft}{\kern0pt}\isaconst{lvgKH}\ \isaconst{sri{\isacharunderscore}{\kern0pt}cnfR}{\isacharparenright}{\kern0pt}{\isacharparenright}{\kern0pt}\ {\isacharparenleft}{\kern0pt}\isaconst{sri{\isacharunderscore}{\kern0pt}tab{\isachardot}{\kern0pt}sgf{\isacharunderscore}{\kern0pt}gfix}\ {\isacharbraceleft}{\kern0pt}{\isadigit{1}}{\isadigit{0}}{\isacharcomma}{\kern0pt}\ {\isadigit{1}}{\isadigit{1}}{\isacharbraceright}{\kern0pt}\ \isaconst{lvnAr}{\isacharparenright}{\kern0pt}\ {\isacharparenleft}{\kern0pt}{\isasymlambda}{\isacharunderscore}{\kern0pt}\ {\isacharunderscore}{\kern0pt}{\isachardot}{\kern0pt}\ {\isacharbrackleft}{\kern0pt}{\isacharbrackright}{\kern0pt}{\isacharparenright}{\kern0pt}{\isacharparenright}{\kern0pt}\ {\isacharparenleft}{\kern0pt}\isaconst{lvgAnte}\ \isaconst{sri{\isacharunderscore}{\kern0pt}cnfR}\ {\isacharparenleft}{\kern0pt}\isaconst{lvgKU}\ \isaconst{sri{\isacharunderscore}{\kern0pt}cnfR}{\isacharparenright}{\kern0pt}\ {\isacharparenleft}{\kern0pt}\isaconst{lvgKH}\ \isaconst{sri{\isacharunderscore}{\kern0pt}cnfR}{\isacharparenright}{\kern0pt}\ {\isadigit{1}}{\isadigit{0}}\ {\isacharbrackleft}{\kern0pt}\isactrlbold n\isaconst{veb{\isacharunderscore}{\kern0pt}code}\ {\isacharparenleft}{\kern0pt}\isaconst{VPhi}\ \isaconst{VZ}\ {\isacharparenleft}{\kern0pt}\isaconst{vfin}\ {\isadigit{1}}{\isacharparenright}{\kern0pt}\ \isaconst{VZ}{\isacharparenright}{\kern0pt}{\isacharcomma}{\kern0pt}\ \isaconst{tc{\isadigit{0}}{\isacharunderscore}{\kern0pt}W}\ \isaconst{tc{\isadigit{0}}{\isacharunderscore}{\kern0pt}cS}\ {\isacharparenleft}{\kern0pt}\isaconst{tc{\isadigit{0}}{\isacharunderscore}{\kern0pt}tc}\ {\isacharparenleft}{\kern0pt}\isactrlbold n\isaconst{veb{\isacharunderscore}{\kern0pt}code}\ {\isacharparenleft}{\kern0pt}\isaconst{VPhi}\ \isaconst{VZ}\ {\isacharparenleft}{\kern0pt}\isaconst{vfin}\ {\isadigit{1}}{\isacharparenright}{\kern0pt}\ \isaconst{VZ}{\isacharparenright}{\kern0pt}{\isacharparenright}{\kern0pt}\ \isaconst{tc{\isadigit{0}}{\isacharunderscore}{\kern0pt}cS}{\isacharparenright}{\kern0pt}{\isacharbrackright}{\kern0pt}\ {\isasymtriangleright}\ \isavar{{\isasymGamma}}{\isacharparenright}{\kern0pt}\ \isaconst{tc{\isadigit{0}}{\isacharunderscore}{\kern0pt}bot}}%
}%
\SNIP{SIGA-Paper-Statements:thm:tcs-y2-not-set-cnf-0}{%
\isakeywordONE{thm}\isamarkupfalse%
\ tcs{\isacharunderscore}{\kern0pt}y{\isadigit{2}}{\isacharunderscore}{\kern0pt}not{\isacharunderscore}{\kern0pt}set{\isacharunderscore}{\kern0pt}cnf%
\isanewline%
}%
\SNIP{SIGA-Paper-Statements:thm:tcs-y2-not-set-cnf-1}{%
\isa{{\isasymlbrakk}\isaconst{wfcW}\ {\isacharparenleft}{\kern0pt}\isaconst{wftx}\ {\isacharbraceleft}{\kern0pt}{\isadigit{1}}{\isadigit{0}}{\isacharcomma}{\kern0pt}\ {\isadigit{1}}{\isadigit{1}}{\isacharbraceright}{\kern0pt}{\isacharparenright}{\kern0pt}\ \isavar{{\isasymGamma}}{\isacharsemicolon}{\kern0pt}\ \isaconst{prf{\isacharunderscore}{\kern0pt}derives{\isachardot}{\kern0pt}entails}\ {\isacharparenleft}{\kern0pt}\isaconst{sri{\isacharunderscore}{\kern0pt}host{\isachardot}{\kern0pt}sri{\isacharunderscore}{\kern0pt}derives}\ {\isacharbraceleft}{\kern0pt}{\isadigit{1}}{\isadigit{0}}{\isacharcomma}{\kern0pt}\ {\isadigit{1}}{\isadigit{1}}{\isacharbraceright}{\kern0pt}\ \isaconst{lvnAr}\ {\isacharparenleft}{\kern0pt}\isaconst{lvgAnte}\ \isaconst{sri{\isacharunderscore}{\kern0pt}cnfR}\ {\isacharparenleft}{\kern0pt}\isaconst{lvgKU}\ \isaconst{sri{\isacharunderscore}{\kern0pt}cnfR}{\isacharparenright}{\kern0pt}\ {\isacharparenleft}{\kern0pt}\isaconst{lvgKH}\ \isaconst{sri{\isacharunderscore}{\kern0pt}cnfR}{\isacharparenright}{\kern0pt}{\isacharparenright}{\kern0pt}\ {\isacharparenleft}{\kern0pt}\isaconst{sri{\isacharunderscore}{\kern0pt}tab{\isachardot}{\kern0pt}sgf{\isacharunderscore}{\kern0pt}gfix}\ {\isacharbraceleft}{\kern0pt}{\isadigit{1}}{\isadigit{0}}{\isacharcomma}{\kern0pt}\ {\isadigit{1}}{\isadigit{1}}{\isacharbraceright}{\kern0pt}\ \isaconst{lvnAr}{\isacharparenright}{\kern0pt}\ {\isacharparenleft}{\kern0pt}{\isasymlambda}{\isacharunderscore}{\kern0pt}\ {\isacharunderscore}{\kern0pt}{\isachardot}{\kern0pt}\ {\isacharbrackleft}{\kern0pt}{\isacharbrackright}{\kern0pt}{\isacharparenright}{\kern0pt}{\isacharparenright}{\kern0pt}\ \isavar{{\isasymGamma}}\ {\isacharparenleft}{\kern0pt}\isaconst{tc{\isadigit{0}}{\isacharunderscore}{\kern0pt}Set}\ \isaconst{tc{\isadigit{0}}{\isacharunderscore}{\kern0pt}y{\isadigit{2}}}{\isacharparenright}{\kern0pt}{\isasymrbrakk}\ {\isasymLongrightarrow}\ \isaconst{prf{\isacharunderscore}{\kern0pt}derives{\isachardot}{\kern0pt}entails}\ {\isacharparenleft}{\kern0pt}\isaconst{sri{\isacharunderscore}{\kern0pt}host{\isachardot}{\kern0pt}sri{\isacharunderscore}{\kern0pt}derives}\ {\isacharbraceleft}{\kern0pt}{\isadigit{1}}{\isadigit{0}}{\isacharcomma}{\kern0pt}\ {\isadigit{1}}{\isadigit{1}}{\isacharbraceright}{\kern0pt}\ \isaconst{lvnAr}\ {\isacharparenleft}{\kern0pt}\isaconst{lvgAnte}\ \isaconst{sri{\isacharunderscore}{\kern0pt}cnfR}\ {\isacharparenleft}{\kern0pt}\isaconst{lvgKU}\ \isaconst{sri{\isacharunderscore}{\kern0pt}cnfR}{\isacharparenright}{\kern0pt}\ {\isacharparenleft}{\kern0pt}\isaconst{lvgKH}\ \isaconst{sri{\isacharunderscore}{\kern0pt}cnfR}{\isacharparenright}{\kern0pt}{\isacharparenright}{\kern0pt}\ {\isacharparenleft}{\kern0pt}\isaconst{sri{\isacharunderscore}{\kern0pt}tab{\isachardot}{\kern0pt}sgf{\isacharunderscore}{\kern0pt}gfix}\ {\isacharbraceleft}{\kern0pt}{\isadigit{1}}{\isadigit{0}}{\isacharcomma}{\kern0pt}\ {\isadigit{1}}{\isadigit{1}}{\isacharbraceright}{\kern0pt}\ \isaconst{lvnAr}{\isacharparenright}{\kern0pt}\ {\isacharparenleft}{\kern0pt}{\isasymlambda}{\isacharunderscore}{\kern0pt}\ {\isacharunderscore}{\kern0pt}{\isachardot}{\kern0pt}\ {\isacharbrackleft}{\kern0pt}{\isacharbrackright}{\kern0pt}{\isacharparenright}{\kern0pt}{\isacharparenright}{\kern0pt}\ \isavar{{\isasymGamma}}\ \isaconst{tc{\isadigit{0}}{\isacharunderscore}{\kern0pt}bot}}%
}%
\SNIP{SIGA-Paper-Statements:thm:tcs-y2-underiv-0}{%
\isakeywordONE{thm}\isamarkupfalse%
\ tcs{\isacharunderscore}{\kern0pt}y{\isadigit{2}}{\isacharunderscore}{\kern0pt}underiv%
\isanewline%
}%
\SNIP{SIGA-Paper-Statements:thm:tcs-y2-underiv-1}{%
\isa{{\isasymnot}\ \isaconst{prf{\isacharunderscore}{\kern0pt}derives{\isachardot}{\kern0pt}entails}\ {\isacharparenleft}{\kern0pt}\isaconst{sri{\isacharunderscore}{\kern0pt}host{\isachardot}{\kern0pt}sri{\isacharunderscore}{\kern0pt}derives}\ {\isacharbraceleft}{\kern0pt}{\isadigit{1}}{\isadigit{0}}{\isacharcomma}{\kern0pt}\ {\isadigit{1}}{\isadigit{1}}{\isacharbraceright}{\kern0pt}\ \isaconst{lvnAr}\ {\isacharparenleft}{\kern0pt}\isaconst{lvgAnte}\ \isaconst{sri{\isacharunderscore}{\kern0pt}cnfR}\ {\isacharparenleft}{\kern0pt}\isaconst{lvgKU}\ \isaconst{sri{\isacharunderscore}{\kern0pt}cnfR}{\isacharparenright}{\kern0pt}\ {\isacharparenleft}{\kern0pt}\isaconst{lvgKH}\ \isaconst{sri{\isacharunderscore}{\kern0pt}cnfR}{\isacharparenright}{\kern0pt}{\isacharparenright}{\kern0pt}\ {\isacharparenleft}{\kern0pt}\isaconst{sri{\isacharunderscore}{\kern0pt}tab{\isachardot}{\kern0pt}sgf{\isacharunderscore}{\kern0pt}gfix}\ {\isacharbraceleft}{\kern0pt}{\isadigit{1}}{\isadigit{0}}{\isacharcomma}{\kern0pt}\ {\isadigit{1}}{\isadigit{1}}{\isacharbraceright}{\kern0pt}\ \isaconst{lvnAr}{\isacharparenright}{\kern0pt}\ {\isacharparenleft}{\kern0pt}{\isasymlambda}{\isacharunderscore}{\kern0pt}\ {\isacharunderscore}{\kern0pt}{\isachardot}{\kern0pt}\ {\isacharbrackleft}{\kern0pt}{\isacharbrackright}{\kern0pt}{\isacharparenright}{\kern0pt}{\isacharparenright}{\kern0pt}\ {\isasymemptyset}\ {\isacharparenleft}{\kern0pt}\isaconst{tc{\isadigit{0}}{\isacharunderscore}{\kern0pt}Set}\ \isaconst{tc{\isadigit{0}}{\isacharunderscore}{\kern0pt}y{\isadigit{2}}}{\isacharparenright}{\kern0pt}}%
}%
\SNIP{SIGA-Paper-Statements:context:lvg+8-0}{%
\isakeywordONE{context}\isamarkupfalse%
\ lvg%
}%
\SNIP{SIGA-Paper-Statements:thm:tcs-mem-all-0}{%
\isakeywordONE{thm}\isamarkupfalse%
\ tcs{\isacharunderscore}{\kern0pt}mem{\isacharunderscore}{\kern0pt}all%
\isanewline%
}%
\SNIP{SIGA-Paper-Statements:thm:tcs-mem-all-1}{%
\isa{{\isasymlbrakk}\isaconst{lvgAccLaw}\ \isafree{Rv}{\isacharsemicolon}{\kern0pt}\ \isaconst{lvgb}\ \isafree{Rv}\ \isafree{Ltv}{\isacharsemicolon}{\kern0pt}\ \isaconst{wfcW}\ {\isacharparenleft}{\kern0pt}\isaconst{wftx}\ {\isacharbraceleft}{\kern0pt}{\isadigit{1}}{\isadigit{0}}{\isacharcomma}{\kern0pt}\ {\isadigit{1}}{\isadigit{1}}{\isacharbraceright}{\kern0pt}{\isacharparenright}{\kern0pt}\ \isavar{{\isasymGamma}}{\isasymrbrakk}\ {\isasymLongrightarrow}\ \isaconst{prf{\isacharunderscore}{\kern0pt}derives{\isachardot}{\kern0pt}entails}\ {\isacharparenleft}{\kern0pt}\isaconst{sri{\isacharunderscore}{\kern0pt}host{\isachardot}{\kern0pt}sri{\isacharunderscore}{\kern0pt}derives}\ {\isacharbraceleft}{\kern0pt}{\isadigit{1}}{\isadigit{0}}{\isacharcomma}{\kern0pt}\ {\isadigit{1}}{\isadigit{1}}{\isacharbraceright}{\kern0pt}\ \isaconst{lvnAr}\ {\isacharparenleft}{\kern0pt}\isaconst{lvgAnte}\ \isafree{Rv}\ {\isacharparenleft}{\kern0pt}\isaconst{lvgKU}\ \isafree{Rv}{\isacharparenright}{\kern0pt}\ {\isacharparenleft}{\kern0pt}\isaconst{lvgKH}\ \isafree{Rv}{\isacharparenright}{\kern0pt}{\isacharparenright}{\kern0pt}\ {\isacharparenleft}{\kern0pt}\isaconst{sri{\isacharunderscore}{\kern0pt}tab{\isachardot}{\kern0pt}sgf{\isacharunderscore}{\kern0pt}gfix}\ {\isacharbraceleft}{\kern0pt}{\isadigit{1}}{\isadigit{0}}{\isacharcomma}{\kern0pt}\ {\isadigit{1}}{\isadigit{1}}{\isacharbraceright}{\kern0pt}\ \isaconst{lvnAr}{\isacharparenright}{\kern0pt}\ {\isacharparenleft}{\kern0pt}{\isasymlambda}{\isacharunderscore}{\kern0pt}\ {\isacharunderscore}{\kern0pt}{\isachardot}{\kern0pt}\ {\isacharbrackleft}{\kern0pt}{\isacharbrackright}{\kern0pt}{\isacharparenright}{\kern0pt}{\isacharparenright}{\kern0pt}\ \isavar{{\isasymGamma}}\ {\isacharparenleft}{\kern0pt}\isactrlbold A\ \isactrlbold {\isasymcdot}\ {\isacharparenleft}{\kern0pt}\isactrlbold {\isasymlambda}{\isacharparenleft}{\kern0pt}\isafree{Rv}\ \isactrlbold {\isasymcdot}\ \isactrlbold v\isactrlsub {\isadigit{0}}\ \isactrlbold {\isasymcdot}\ {\isacharparenleft}{\kern0pt}\isactrlbold n\isavar{b}{\isacharparenright}{\kern0pt}\ \isactrlbold {\isasymlongrightarrow}\ \isaconst{lvgAnte}\ \isafree{Rv}\ {\isacharparenleft}{\kern0pt}\isaconst{lvgKU}\ \isafree{Rv}{\isacharparenright}{\kern0pt}\ {\isacharparenleft}{\kern0pt}\isaconst{lvgKH}\ \isafree{Rv}{\isacharparenright}{\kern0pt}\ {\isadigit{1}}{\isadigit{0}}\ {\isacharbrackleft}{\kern0pt}\isactrlbold n\isavar{b}{\isacharcomma}{\kern0pt}\ \isaconst{tc{\isadigit{0}}{\isacharunderscore}{\kern0pt}W}\ \isaconst{tc{\isadigit{0}}{\isacharunderscore}{\kern0pt}cS}\ {\isacharparenleft}{\kern0pt}\isaconst{tc{\isadigit{0}}{\isacharunderscore}{\kern0pt}tc}\ \isactrlbold v\isactrlsub {\isadigit{0}}\ \isaconst{tc{\isadigit{0}}{\isacharunderscore}{\kern0pt}cS}{\isacharparenright}{\kern0pt}{\isacharbrackright}{\kern0pt}{\isacharparenright}{\kern0pt}{\isacharparenright}{\kern0pt}{\isacharparenright}{\kern0pt}}%
}%
\SNIP{SIGA-Paper-Statements:thm:tcs-mem-allG-0}{%
\isakeywordONE{thm}\isamarkupfalse%
\ tcs{\isacharunderscore}{\kern0pt}mem{\isacharunderscore}{\kern0pt}allG%
\isanewline%
}%
\SNIP{SIGA-Paper-Statements:thm:tcs-mem-allG-1}{%
\isa{{\isasymlbrakk}\isaconst{lvgAccLaw}\ \isafree{Rv}{\isacharsemicolon}{\kern0pt}\ \isaconst{lvgb}\ \isafree{Rv}\ \isafree{Ltv}{\isacharsemicolon}{\kern0pt}\ \isaconst{wfcW}\ {\isacharparenleft}{\kern0pt}\isaconst{wftx}\ {\isacharbraceleft}{\kern0pt}{\isadigit{1}}{\isadigit{0}}{\isacharcomma}{\kern0pt}\ {\isadigit{1}}{\isadigit{1}}{\isacharbraceright}{\kern0pt}{\isacharparenright}{\kern0pt}\ \isavar{{\isasymGamma}}{\isacharsemicolon}{\kern0pt}\ {\isasymAnd}\isabound{f}\ \isabound{w}{\isachardot}{\kern0pt}\ \isabound{f}\ {\isasymdownharpoonleft}\ \isavar{gd}\ \isabound{w}\ {\isacharequal}{\kern0pt}\ \isavar{gd}\ {\isacharparenleft}{\kern0pt}\isabound{f}\ {\isasymdownharpoonleft}\ \isabound{w}{\isacharparenright}{\kern0pt}{\isacharsemicolon}{\kern0pt}\ {\isasymAnd}\isabound{w}{\isachardot}{\kern0pt}\ \isaconst{wft}\ \isabound{w}\ {\isasymLongrightarrow}\ \isaconst{wft}\ {\isacharparenleft}{\kern0pt}\isavar{gd}\ \isabound{w}{\isacharparenright}{\kern0pt}{\isacharsemicolon}{\kern0pt}\ {\isasymAnd}\isabound{{\isasymTheta}}\ \isabound{w}{\isachardot}{\kern0pt}\ \isabound{{\isasymTheta}}\ {\isasymturnstile}\ \isabound{w}\ \isactrlbold N\ {\isasymLongrightarrow}\ \isabound{{\isasymTheta}}\ {\isasymturnstile}\ \isavar{gd}\ \isabound{w}\ \isactrlbold B{\isasymrbrakk}\ {\isasymLongrightarrow}\ \isaconst{prf{\isacharunderscore}{\kern0pt}derives{\isachardot}{\kern0pt}entails}\ {\isacharparenleft}{\kern0pt}\isaconst{sri{\isacharunderscore}{\kern0pt}host{\isachardot}{\kern0pt}sri{\isacharunderscore}{\kern0pt}derives}\ {\isacharbraceleft}{\kern0pt}{\isadigit{1}}{\isadigit{0}}{\isacharcomma}{\kern0pt}\ {\isadigit{1}}{\isadigit{1}}{\isacharbraceright}{\kern0pt}\ \isaconst{lvnAr}\ {\isacharparenleft}{\kern0pt}\isaconst{lvgAnte}\ \isafree{Rv}\ {\isacharparenleft}{\kern0pt}\isaconst{lvgKU}\ \isafree{Rv}{\isacharparenright}{\kern0pt}\ {\isacharparenleft}{\kern0pt}\isaconst{lvgKH}\ \isafree{Rv}{\isacharparenright}{\kern0pt}{\isacharparenright}{\kern0pt}\ {\isacharparenleft}{\kern0pt}\isaconst{sri{\isacharunderscore}{\kern0pt}tab{\isachardot}{\kern0pt}sgf{\isacharunderscore}{\kern0pt}gfix}\ {\isacharbraceleft}{\kern0pt}{\isadigit{1}}{\isadigit{0}}{\isacharcomma}{\kern0pt}\ {\isadigit{1}}{\isadigit{1}}{\isacharbraceright}{\kern0pt}\ \isaconst{lvnAr}{\isacharparenright}{\kern0pt}\ {\isacharparenleft}{\kern0pt}{\isasymlambda}{\isacharunderscore}{\kern0pt}\ {\isacharunderscore}{\kern0pt}{\isachardot}{\kern0pt}\ {\isacharbrackleft}{\kern0pt}{\isacharbrackright}{\kern0pt}{\isacharparenright}{\kern0pt}{\isacharparenright}{\kern0pt}\ \isavar{{\isasymGamma}}\ {\isacharparenleft}{\kern0pt}\isactrlbold A\ \isactrlbold {\isasymcdot}\ {\isacharparenleft}{\kern0pt}\isactrlbold {\isasymlambda}{\isacharparenleft}{\kern0pt}\isavar{gd}\ \isactrlbold v\isactrlsub {\isadigit{0}}\ \isactrlbold {\isasymand}\ \isafree{Rv}\ \isactrlbold {\isasymcdot}\ \isactrlbold v\isactrlsub {\isadigit{0}}\ \isactrlbold {\isasymcdot}\ {\isacharparenleft}{\kern0pt}\isactrlbold n\isavar{b}{\isacharparenright}{\kern0pt}\ \isactrlbold {\isasymlongrightarrow}\ \isaconst{lvgAnte}\ \isafree{Rv}\ {\isacharparenleft}{\kern0pt}\isaconst{lvgKU}\ \isafree{Rv}{\isacharparenright}{\kern0pt}\ {\isacharparenleft}{\kern0pt}\isaconst{lvgKH}\ \isafree{Rv}{\isacharparenright}{\kern0pt}\ {\isadigit{1}}{\isadigit{0}}\ {\isacharbrackleft}{\kern0pt}\isactrlbold n\isavar{b}{\isacharcomma}{\kern0pt}\ \isaconst{tc{\isadigit{0}}{\isacharunderscore}{\kern0pt}W}\ \isaconst{tc{\isadigit{0}}{\isacharunderscore}{\kern0pt}cS}\ {\isacharparenleft}{\kern0pt}\isaconst{tc{\isadigit{0}}{\isacharunderscore}{\kern0pt}tc}\ \isactrlbold v\isactrlsub {\isadigit{0}}\ \isaconst{tc{\isadigit{0}}{\isacharunderscore}{\kern0pt}cS}{\isacharparenright}{\kern0pt}{\isacharbrackright}{\kern0pt}{\isacharparenright}{\kern0pt}{\isacharparenright}{\kern0pt}{\isacharparenright}{\kern0pt}}%
}%
\SNIP{SIGA-Paper-Statements:context:rga+75-0}{%
\isakeywordONE{context}\isamarkupfalse%
\ rga%
}%
\SNIP{SIGA-Paper-Statements:thm:tcs-mem-all-om-0}{%
\isakeywordONE{thm}\isamarkupfalse%
\ tcs{\isacharunderscore}{\kern0pt}mem{\isacharunderscore}{\kern0pt}all{\isacharunderscore}{\kern0pt}om%
\isanewline%
}%
\SNIP{SIGA-Paper-Statements:thm:tcs-mem-all-om-1}{%
\isa{\isaconst{wfcW}\ {\isacharparenleft}{\kern0pt}\isaconst{wftx}\ {\isacharbraceleft}{\kern0pt}{\isadigit{1}}{\isadigit{0}}{\isacharcomma}{\kern0pt}\ {\isadigit{1}}{\isadigit{1}}{\isacharbraceright}{\kern0pt}{\isacharparenright}{\kern0pt}\ \isavar{{\isasymGamma}}\ {\isasymLongrightarrow}\ \isaconst{prf{\isacharunderscore}{\kern0pt}derives{\isachardot}{\kern0pt}entails}\ {\isacharparenleft}{\kern0pt}\isaconst{sri{\isacharunderscore}{\kern0pt}host{\isachardot}{\kern0pt}sri{\isacharunderscore}{\kern0pt}derives}\ {\isacharbraceleft}{\kern0pt}{\isadigit{1}}{\isadigit{0}}{\isacharcomma}{\kern0pt}\ {\isadigit{1}}{\isadigit{1}}{\isacharbraceright}{\kern0pt}\ \isaconst{lvnAr}\ {\isacharparenleft}{\kern0pt}\isaconst{lvgAnte}\ \isaconst{sri{\isacharunderscore}{\kern0pt}cnfR}\ {\isacharparenleft}{\kern0pt}\isaconst{lvgKU}\ \isaconst{sri{\isacharunderscore}{\kern0pt}cnfR}{\isacharparenright}{\kern0pt}\ {\isacharparenleft}{\kern0pt}\isaconst{lvgKH}\ \isaconst{sri{\isacharunderscore}{\kern0pt}cnfR}{\isacharparenright}{\kern0pt}{\isacharparenright}{\kern0pt}\ {\isacharparenleft}{\kern0pt}\isaconst{sri{\isacharunderscore}{\kern0pt}tab{\isachardot}{\kern0pt}sgf{\isacharunderscore}{\kern0pt}gfix}\ {\isacharbraceleft}{\kern0pt}{\isadigit{1}}{\isadigit{0}}{\isacharcomma}{\kern0pt}\ {\isadigit{1}}{\isadigit{1}}{\isacharbraceright}{\kern0pt}\ \isaconst{lvnAr}{\isacharparenright}{\kern0pt}\ {\isacharparenleft}{\kern0pt}{\isasymlambda}{\isacharunderscore}{\kern0pt}\ {\isacharunderscore}{\kern0pt}{\isachardot}{\kern0pt}\ {\isacharbrackleft}{\kern0pt}{\isacharbrackright}{\kern0pt}{\isacharparenright}{\kern0pt}{\isacharparenright}{\kern0pt}\ \isavar{{\isasymGamma}}\ {\isacharparenleft}{\kern0pt}\isactrlbold A\ \isactrlbold {\isasymcdot}\ {\isacharparenleft}{\kern0pt}\isactrlbold {\isasymlambda}{\isacharparenleft}{\kern0pt}\isaconst{sri{\isacharunderscore}{\kern0pt}cnfR}\ \isactrlbold {\isasymcdot}\ \isactrlbold v\isactrlsub {\isadigit{0}}\ \isactrlbold {\isasymcdot}\ {\isacharparenleft}{\kern0pt}\isactrlbold n\isaconst{veb{\isacharunderscore}{\kern0pt}code}\ {\isacharparenleft}{\kern0pt}\isaconst{VPhi}\ \isaconst{VZ}\ {\isacharparenleft}{\kern0pt}\isaconst{vfin}\ {\isadigit{1}}{\isacharparenright}{\kern0pt}\ \isaconst{VZ}{\isacharparenright}{\kern0pt}{\isacharparenright}{\kern0pt}\ \isactrlbold {\isasymlongrightarrow}\ \isaconst{lvgAnte}\ \isaconst{sri{\isacharunderscore}{\kern0pt}cnfR}\ {\isacharparenleft}{\kern0pt}\isaconst{lvgKU}\ \isaconst{sri{\isacharunderscore}{\kern0pt}cnfR}{\isacharparenright}{\kern0pt}\ {\isacharparenleft}{\kern0pt}\isaconst{lvgKH}\ \isaconst{sri{\isacharunderscore}{\kern0pt}cnfR}{\isacharparenright}{\kern0pt}\ {\isadigit{1}}{\isadigit{0}}\ {\isacharbrackleft}{\kern0pt}\isactrlbold n\isaconst{veb{\isacharunderscore}{\kern0pt}code}\ {\isacharparenleft}{\kern0pt}\isaconst{VPhi}\ \isaconst{VZ}\ {\isacharparenleft}{\kern0pt}\isaconst{vfin}\ {\isadigit{1}}{\isacharparenright}{\kern0pt}\ \isaconst{VZ}{\isacharparenright}{\kern0pt}{\isacharcomma}{\kern0pt}\ \isaconst{tc{\isadigit{0}}{\isacharunderscore}{\kern0pt}W}\ \isaconst{tc{\isadigit{0}}{\isacharunderscore}{\kern0pt}cS}\ {\isacharparenleft}{\kern0pt}\isaconst{tc{\isadigit{0}}{\isacharunderscore}{\kern0pt}tc}\ \isactrlbold v\isactrlsub {\isadigit{0}}\ \isaconst{tc{\isadigit{0}}{\isacharunderscore}{\kern0pt}cS}{\isacharparenright}{\kern0pt}{\isacharbrackright}{\kern0pt}{\isacharparenright}{\kern0pt}{\isacharparenright}{\kern0pt}{\isacharparenright}{\kern0pt}}%
}%
\SNIP{SIGA-Paper-Statements:thm:tcs-mem-all-omV-0}{%
\isakeywordONE{thm}\isamarkupfalse%
\ tcs{\isacharunderscore}{\kern0pt}mem{\isacharunderscore}{\kern0pt}all{\isacharunderscore}{\kern0pt}omV%
\isanewline%
}%
\SNIP{SIGA-Paper-Statements:thm:tcs-mem-all-omV-1}{%
\isa{\isaconst{wfcW}\ {\isacharparenleft}{\kern0pt}\isaconst{wftx}\ {\isacharbraceleft}{\kern0pt}{\isadigit{1}}{\isadigit{0}}{\isacharcomma}{\kern0pt}\ {\isadigit{1}}{\isadigit{1}}{\isacharbraceright}{\kern0pt}{\isacharparenright}{\kern0pt}\ \isavar{{\isasymGamma}}\ {\isasymLongrightarrow}\ \isaconst{prf{\isacharunderscore}{\kern0pt}derives{\isachardot}{\kern0pt}entails}\ {\isacharparenleft}{\kern0pt}\isaconst{sri{\isacharunderscore}{\kern0pt}host{\isachardot}{\kern0pt}sri{\isacharunderscore}{\kern0pt}derives}\ {\isacharbraceleft}{\kern0pt}{\isadigit{1}}{\isadigit{0}}{\isacharcomma}{\kern0pt}\ {\isadigit{1}}{\isadigit{1}}{\isacharbraceright}{\kern0pt}\ \isaconst{lvnAr}\ {\isacharparenleft}{\kern0pt}\isaconst{lvgAnte}\ \isaconst{sri{\isacharunderscore}{\kern0pt}cnfR}\ {\isacharparenleft}{\kern0pt}\isaconst{lvgKU}\ \isaconst{sri{\isacharunderscore}{\kern0pt}cnfR}{\isacharparenright}{\kern0pt}\ {\isacharparenleft}{\kern0pt}\isaconst{lvgKH}\ \isaconst{sri{\isacharunderscore}{\kern0pt}cnfR}{\isacharparenright}{\kern0pt}{\isacharparenright}{\kern0pt}\ {\isacharparenleft}{\kern0pt}\isaconst{sri{\isacharunderscore}{\kern0pt}tab{\isachardot}{\kern0pt}sgf{\isacharunderscore}{\kern0pt}gfix}\ {\isacharbraceleft}{\kern0pt}{\isadigit{1}}{\isadigit{0}}{\isacharcomma}{\kern0pt}\ {\isadigit{1}}{\isadigit{1}}{\isacharbraceright}{\kern0pt}\ \isaconst{lvnAr}{\isacharparenright}{\kern0pt}\ {\isacharparenleft}{\kern0pt}{\isasymlambda}{\isacharunderscore}{\kern0pt}\ {\isacharunderscore}{\kern0pt}{\isachardot}{\kern0pt}\ {\isacharbrackleft}{\kern0pt}{\isacharbrackright}{\kern0pt}{\isacharparenright}{\kern0pt}{\isacharparenright}{\kern0pt}\ \isavar{{\isasymGamma}}\ {\isacharparenleft}{\kern0pt}\isactrlbold A\ \isactrlbold {\isasymcdot}\ {\isacharparenleft}{\kern0pt}\isactrlbold {\isasymlambda}{\isacharparenleft}{\kern0pt}\isactrlbold {\isasymnot}\isaconst{cmp}\ \isaconst{isCNFIdx}\ \isactrlbold {\isasymcdot}\ \isactrlbold {\isadigit{0}}\ \isactrlbold {\isasymcdot}\ \isactrlbold v\isactrlsub {\isadigit{0}}\ \isactrlbold {\isacharequal}{\kern0pt}\ \isactrlbold {\isadigit{0}}\ \isactrlbold {\isasymand}\ \isaconst{sri{\isacharunderscore}{\kern0pt}cnfR}\ \isactrlbold {\isasymcdot}\ \isactrlbold v\isactrlsub {\isadigit{0}}\ \isactrlbold {\isasymcdot}\ {\isacharparenleft}{\kern0pt}\isactrlbold n\isaconst{veb{\isacharunderscore}{\kern0pt}code}\ {\isacharparenleft}{\kern0pt}\isaconst{VPhi}\ \isaconst{VZ}\ {\isacharparenleft}{\kern0pt}\isaconst{vfin}\ {\isadigit{1}}{\isacharparenright}{\kern0pt}\ \isaconst{VZ}{\isacharparenright}{\kern0pt}{\isacharparenright}{\kern0pt}\ \isactrlbold {\isasymlongrightarrow}\ \isaconst{lvgAnte}\ \isaconst{sri{\isacharunderscore}{\kern0pt}cnfR}\ {\isacharparenleft}{\kern0pt}\isaconst{lvgKU}\ \isaconst{sri{\isacharunderscore}{\kern0pt}cnfR}{\isacharparenright}{\kern0pt}\ {\isacharparenleft}{\kern0pt}\isaconst{lvgKH}\ \isaconst{sri{\isacharunderscore}{\kern0pt}cnfR}{\isacharparenright}{\kern0pt}\ {\isadigit{1}}{\isadigit{0}}\ {\isacharbrackleft}{\kern0pt}\isactrlbold n\isaconst{veb{\isacharunderscore}{\kern0pt}code}\ {\isacharparenleft}{\kern0pt}\isaconst{VPhi}\ \isaconst{VZ}\ {\isacharparenleft}{\kern0pt}\isaconst{vfin}\ {\isadigit{1}}{\isacharparenright}{\kern0pt}\ \isaconst{VZ}{\isacharparenright}{\kern0pt}{\isacharcomma}{\kern0pt}\ \isaconst{tc{\isadigit{0}}{\isacharunderscore}{\kern0pt}W}\ \isaconst{tc{\isadigit{0}}{\isacharunderscore}{\kern0pt}cS}\ {\isacharparenleft}{\kern0pt}\isaconst{tc{\isadigit{0}}{\isacharunderscore}{\kern0pt}tc}\ \isactrlbold v\isactrlsub {\isadigit{0}}\ \isaconst{tc{\isadigit{0}}{\isacharunderscore}{\kern0pt}cS}{\isacharparenright}{\kern0pt}{\isacharbrackright}{\kern0pt}{\isacharparenright}{\kern0pt}{\isacharparenright}{\kern0pt}{\isacharparenright}{\kern0pt}}%
}%
\SNIP{SIGA-Paper-Statements:thm:tcs-noncode-lt-om-0}{%
\isakeywordONE{thm}\isamarkupfalse%
\ tcs{\isacharunderscore}{\kern0pt}noncode{\isacharunderscore}{\kern0pt}lt{\isacharunderscore}{\kern0pt}om%
\isanewline%
}%
\SNIP{SIGA-Paper-Statements:thm:tcs-noncode-lt-om-1}{%
\isa{\isaconst{pr{\isadigit{2}}fi}\ \isaconst{isCNFIdx}\ {\isadigit{0}}\ \isavar{k}\ {\isacharequal}{\kern0pt}\ {\isadigit{0}}\ {\isasymLongrightarrow}\ \isavar{{\isasymGamma}}\ {\isasymturnstile}\ \isaconst{sri{\isacharunderscore}{\kern0pt}cnfR}\ \isactrlbold {\isasymcdot}\ {\isacharparenleft}{\kern0pt}\isactrlbold n\isavar{k}{\isacharparenright}{\kern0pt}\ \isactrlbold {\isasymcdot}\ {\isacharparenleft}{\kern0pt}\isactrlbold n\isaconst{veb{\isacharunderscore}{\kern0pt}code}\ {\isacharparenleft}{\kern0pt}\isaconst{VPhi}\ \isaconst{VZ}\ {\isacharparenleft}{\kern0pt}\isaconst{vfin}\ {\isadigit{1}}{\isacharparenright}{\kern0pt}\ \isaconst{VZ}{\isacharparenright}{\kern0pt}{\isacharparenright}{\kern0pt}}%
}%
\SNIP{SIGA-Paper-Statements:context:lvg+9-0}{%
\isakeywordONE{context}\isamarkupfalse%
\ lvg%
}%
\SNIP{SIGA-Paper-Statements:thm:tcs-self-bot-0}{%
\isakeywordONE{thm}\isamarkupfalse%
\ tcs{\isacharunderscore}{\kern0pt}self{\isacharunderscore}{\kern0pt}bot%
\isanewline%
}%
\SNIP{SIGA-Paper-Statements:thm:tcs-self-bot-1}{%
\isa{{\isasymlbrakk}\isaconst{lvgAccLaw}\ \isafree{Rv}{\isacharsemicolon}{\kern0pt}\ \isaconst{wfcW}\ {\isacharparenleft}{\kern0pt}\isaconst{wftx}\ {\isacharbraceleft}{\kern0pt}{\isadigit{1}}{\isadigit{0}}{\isacharcomma}{\kern0pt}\ {\isadigit{1}}{\isadigit{1}}{\isacharbraceright}{\kern0pt}{\isacharparenright}{\kern0pt}\ \isavar{{\isasymGamma}}{\isasymrbrakk}\ {\isasymLongrightarrow}\ \isaconst{prf{\isacharunderscore}{\kern0pt}derives{\isachardot}{\kern0pt}entails}\ {\isacharparenleft}{\kern0pt}\isaconst{sri{\isacharunderscore}{\kern0pt}host{\isachardot}{\kern0pt}sri{\isacharunderscore}{\kern0pt}derives}\ {\isacharbraceleft}{\kern0pt}{\isadigit{1}}{\isadigit{0}}{\isacharcomma}{\kern0pt}\ {\isadigit{1}}{\isadigit{1}}{\isacharbraceright}{\kern0pt}\ \isaconst{lvnAr}\ {\isacharparenleft}{\kern0pt}\isaconst{lvgAnte}\ \isafree{Rv}\ {\isacharparenleft}{\kern0pt}\isaconst{lvgKU}\ \isafree{Rv}{\isacharparenright}{\kern0pt}\ {\isacharparenleft}{\kern0pt}\isaconst{lvgKH}\ \isafree{Rv}{\isacharparenright}{\kern0pt}{\isacharparenright}{\kern0pt}\ {\isacharparenleft}{\kern0pt}\isaconst{sri{\isacharunderscore}{\kern0pt}tab{\isachardot}{\kern0pt}sgf{\isacharunderscore}{\kern0pt}gfix}\ {\isacharbraceleft}{\kern0pt}{\isadigit{1}}{\isadigit{0}}{\isacharcomma}{\kern0pt}\ {\isadigit{1}}{\isadigit{1}}{\isacharbraceright}{\kern0pt}\ \isaconst{lvnAr}{\isacharparenright}{\kern0pt}\ {\isacharparenleft}{\kern0pt}{\isasymlambda}{\isacharunderscore}{\kern0pt}\ {\isacharunderscore}{\kern0pt}{\isachardot}{\kern0pt}\ {\isacharbrackleft}{\kern0pt}{\isacharbrackright}{\kern0pt}{\isacharparenright}{\kern0pt}{\isacharparenright}{\kern0pt}\ {\isacharparenleft}{\kern0pt}\isaconst{lvgTO}\ \isafree{Rv}\ {\isacharparenleft}{\kern0pt}\isaconst{lvgKU}\ \isafree{Rv}{\isacharparenright}{\kern0pt}\ {\isacharparenleft}{\kern0pt}\isaconst{lvgKH}\ \isafree{Rv}{\isacharparenright}{\kern0pt}\ {\isacharparenleft}{\kern0pt}\isactrlbold n\isavar{a}{\isacharparenright}{\kern0pt}\ \isactrlbold {\isasymcdot}\ \isaconst{tc{\isadigit{0}}{\isacharunderscore}{\kern0pt}W}\ \isaconst{tc{\isadigit{0}}{\isacharunderscore}{\kern0pt}cS}\ {\isacharparenleft}{\kern0pt}\isaconst{tc{\isadigit{0}}{\isacharunderscore}{\kern0pt}tc}\ {\isacharparenleft}{\kern0pt}\isactrlbold n\isavar{a}{\isacharparenright}{\kern0pt}\ \isaconst{tc{\isadigit{0}}{\isacharunderscore}{\kern0pt}cS}{\isacharparenright}{\kern0pt}\ {\isasymtriangleright}\ \isavar{{\isasymGamma}}{\isacharparenright}{\kern0pt}\ \isaconst{tc{\isadigit{0}}{\isacharunderscore}{\kern0pt}bot}}%
}%
\SNIP{SIGA-Paper-Statements:thm:tcs-down-0}{%
\isakeywordONE{thm}\isamarkupfalse%
\ tcs{\isacharunderscore}{\kern0pt}down%
\isanewline%
}%
\SNIP{SIGA-Paper-Statements:thm:tcs-down-1}{%
\isa{{\isasymlbrakk}\isaconst{lvgAccLaw}\ \isafree{Rv}{\isacharsemicolon}{\kern0pt}\ \isaconst{wfcW}\ {\isacharparenleft}{\kern0pt}\isaconst{wftx}\ {\isacharbraceleft}{\kern0pt}{\isadigit{1}}{\isadigit{0}}{\isacharcomma}{\kern0pt}\ {\isadigit{1}}{\isadigit{1}}{\isacharbraceright}{\kern0pt}{\isacharparenright}{\kern0pt}\ \isavar{{\isasymGamma}}{\isacharsemicolon}{\kern0pt}\ \isaconst{prf{\isacharunderscore}{\kern0pt}derives{\isachardot}{\kern0pt}entails}\ {\isacharparenleft}{\kern0pt}\isaconst{sri{\isacharunderscore}{\kern0pt}host{\isachardot}{\kern0pt}sri{\isacharunderscore}{\kern0pt}derives}\ {\isacharbraceleft}{\kern0pt}{\isadigit{1}}{\isadigit{0}}{\isacharcomma}{\kern0pt}\ {\isadigit{1}}{\isadigit{1}}{\isacharbraceright}{\kern0pt}\ \isaconst{lvnAr}\ {\isacharparenleft}{\kern0pt}\isaconst{lvgAnte}\ \isafree{Rv}\ {\isacharparenleft}{\kern0pt}\isaconst{lvgKU}\ \isafree{Rv}{\isacharparenright}{\kern0pt}\ {\isacharparenleft}{\kern0pt}\isaconst{lvgKH}\ \isafree{Rv}{\isacharparenright}{\kern0pt}{\isacharparenright}{\kern0pt}\ {\isacharparenleft}{\kern0pt}\isaconst{sri{\isacharunderscore}{\kern0pt}tab{\isachardot}{\kern0pt}sgf{\isacharunderscore}{\kern0pt}gfix}\ {\isacharbraceleft}{\kern0pt}{\isadigit{1}}{\isadigit{0}}{\isacharcomma}{\kern0pt}\ {\isadigit{1}}{\isadigit{1}}{\isacharbraceright}{\kern0pt}\ \isaconst{lvnAr}{\isacharparenright}{\kern0pt}\ {\isacharparenleft}{\kern0pt}{\isasymlambda}{\isacharunderscore}{\kern0pt}\ {\isacharunderscore}{\kern0pt}{\isachardot}{\kern0pt}\ {\isacharbrackleft}{\kern0pt}{\isacharbrackright}{\kern0pt}{\isacharparenright}{\kern0pt}{\isacharparenright}{\kern0pt}\ \isavar{{\isasymGamma}}\ {\isacharparenleft}{\kern0pt}\isafree{Rv}\ \isactrlbold {\isasymcdot}\ {\isacharparenleft}{\kern0pt}\isactrlbold n\isavar{a}{\isacharparenright}{\kern0pt}\ \isactrlbold {\isasymcdot}\ {\isacharparenleft}{\kern0pt}\isactrlbold n\isavar{b}{\isacharparenright}{\kern0pt}{\isacharparenright}{\kern0pt}{\isasymrbrakk}\ {\isasymLongrightarrow}\ \isaconst{prf{\isacharunderscore}{\kern0pt}derives{\isachardot}{\kern0pt}entails}\ {\isacharparenleft}{\kern0pt}\isaconst{sri{\isacharunderscore}{\kern0pt}host{\isachardot}{\kern0pt}sri{\isacharunderscore}{\kern0pt}derives}\ {\isacharbraceleft}{\kern0pt}{\isadigit{1}}{\isadigit{0}}{\isacharcomma}{\kern0pt}\ {\isadigit{1}}{\isadigit{1}}{\isacharbraceright}{\kern0pt}\ \isaconst{lvnAr}\ {\isacharparenleft}{\kern0pt}\isaconst{lvgAnte}\ \isafree{Rv}\ {\isacharparenleft}{\kern0pt}\isaconst{lvgKU}\ \isafree{Rv}{\isacharparenright}{\kern0pt}\ {\isacharparenleft}{\kern0pt}\isaconst{lvgKH}\ \isafree{Rv}{\isacharparenright}{\kern0pt}{\isacharparenright}{\kern0pt}\ {\isacharparenleft}{\kern0pt}\isaconst{sri{\isacharunderscore}{\kern0pt}tab{\isachardot}{\kern0pt}sgf{\isacharunderscore}{\kern0pt}gfix}\ {\isacharbraceleft}{\kern0pt}{\isadigit{1}}{\isadigit{0}}{\isacharcomma}{\kern0pt}\ {\isadigit{1}}{\isadigit{1}}{\isacharbraceright}{\kern0pt}\ \isaconst{lvnAr}{\isacharparenright}{\kern0pt}\ {\isacharparenleft}{\kern0pt}{\isasymlambda}{\isacharunderscore}{\kern0pt}\ {\isacharunderscore}{\kern0pt}{\isachardot}{\kern0pt}\ {\isacharbrackleft}{\kern0pt}{\isacharbrackright}{\kern0pt}{\isacharparenright}{\kern0pt}{\isacharparenright}{\kern0pt}\ \isavar{{\isasymGamma}}\ {\isacharparenleft}{\kern0pt}\isaconst{lvgTO}\ \isafree{Rv}\ {\isacharparenleft}{\kern0pt}\isaconst{lvgKU}\ \isafree{Rv}{\isacharparenright}{\kern0pt}\ {\isacharparenleft}{\kern0pt}\isaconst{lvgKH}\ \isafree{Rv}{\isacharparenright}{\kern0pt}\ {\isacharparenleft}{\kern0pt}\isactrlbold n\isavar{b}{\isacharparenright}{\kern0pt}\ \isactrlbold {\isasymcdot}\ \isaconst{tc{\isadigit{0}}{\isacharunderscore}{\kern0pt}W}\ \isaconst{tc{\isadigit{0}}{\isacharunderscore}{\kern0pt}cS}\ {\isacharparenleft}{\kern0pt}\isaconst{tc{\isadigit{0}}{\isacharunderscore}{\kern0pt}tc}\ {\isacharparenleft}{\kern0pt}\isactrlbold n\isavar{a}{\isacharparenright}{\kern0pt}\ \isaconst{tc{\isadigit{0}}{\isacharunderscore}{\kern0pt}cS}{\isacharparenright}{\kern0pt}{\isacharparenright}{\kern0pt}\ {\isasymand}\ \isaconst{prf{\isacharunderscore}{\kern0pt}derives{\isachardot}{\kern0pt}entails}\ {\isacharparenleft}{\kern0pt}\isaconst{sri{\isacharunderscore}{\kern0pt}host{\isachardot}{\kern0pt}sri{\isacharunderscore}{\kern0pt}derives}\ {\isacharbraceleft}{\kern0pt}{\isadigit{1}}{\isadigit{0}}{\isacharcomma}{\kern0pt}\ {\isadigit{1}}{\isadigit{1}}{\isacharbraceright}{\kern0pt}\ \isaconst{lvnAr}\ {\isacharparenleft}{\kern0pt}\isaconst{lvgAnte}\ \isafree{Rv}\ {\isacharparenleft}{\kern0pt}\isaconst{lvgKU}\ \isafree{Rv}{\isacharparenright}{\kern0pt}\ {\isacharparenleft}{\kern0pt}\isaconst{lvgKH}\ \isafree{Rv}{\isacharparenright}{\kern0pt}{\isacharparenright}{\kern0pt}\ {\isacharparenleft}{\kern0pt}\isaconst{sri{\isacharunderscore}{\kern0pt}tab{\isachardot}{\kern0pt}sgf{\isacharunderscore}{\kern0pt}gfix}\ {\isacharbraceleft}{\kern0pt}{\isadigit{1}}{\isadigit{0}}{\isacharcomma}{\kern0pt}\ {\isadigit{1}}{\isadigit{1}}{\isacharbraceright}{\kern0pt}\ \isaconst{lvnAr}{\isacharparenright}{\kern0pt}\ {\isacharparenleft}{\kern0pt}{\isasymlambda}{\isacharunderscore}{\kern0pt}\ {\isacharunderscore}{\kern0pt}{\isachardot}{\kern0pt}\ {\isacharbrackleft}{\kern0pt}{\isacharbrackright}{\kern0pt}{\isacharparenright}{\kern0pt}{\isacharparenright}{\kern0pt}\ {\isacharparenleft}{\kern0pt}\isaconst{lvgTO}\ \isafree{Rv}\ {\isacharparenleft}{\kern0pt}\isaconst{lvgKU}\ \isafree{Rv}{\isacharparenright}{\kern0pt}\ {\isacharparenleft}{\kern0pt}\isaconst{lvgKH}\ \isafree{Rv}{\isacharparenright}{\kern0pt}\ {\isacharparenleft}{\kern0pt}\isactrlbold n\isavar{a}{\isacharparenright}{\kern0pt}\ \isactrlbold {\isasymcdot}\ \isaconst{tc{\isadigit{0}}{\isacharunderscore}{\kern0pt}W}\ \isaconst{tc{\isadigit{0}}{\isacharunderscore}{\kern0pt}cS}\ {\isacharparenleft}{\kern0pt}\isaconst{tc{\isadigit{0}}{\isacharunderscore}{\kern0pt}tc}\ {\isacharparenleft}{\kern0pt}\isactrlbold n\isavar{a}{\isacharparenright}{\kern0pt}\ \isaconst{tc{\isadigit{0}}{\isacharunderscore}{\kern0pt}cS}{\isacharparenright}{\kern0pt}\ {\isasymtriangleright}\ \isavar{{\isasymGamma}}{\isacharparenright}{\kern0pt}\ \isaconst{tc{\isadigit{0}}{\isacharunderscore}{\kern0pt}bot}}%
}%
\SNIP{SIGA-Paper-Statements:context:rga+76-0}{%
\isakeywordONE{context}\isamarkupfalse%
\ rga%
}%
\SNIP{SIGA-Paper-Statements:thm:tcs-down-num-0}{%
\isakeywordONE{thm}\isamarkupfalse%
\ tcs{\isacharunderscore}{\kern0pt}down{\isacharunderscore}{\kern0pt}num%
\isanewline%
}%
\SNIP{SIGA-Paper-Statements:thm:tcs-down-num-1}{%
\isa{{\isasymlbrakk}\isavar{a}\ {\isacharless}{\kern0pt}\ \isavar{b}{\isacharsemicolon}{\kern0pt}\ \isaconst{wfcW}\ {\isacharparenleft}{\kern0pt}\isaconst{wftx}\ {\isacharbraceleft}{\kern0pt}{\isadigit{1}}{\isadigit{0}}{\isacharcomma}{\kern0pt}\ {\isadigit{1}}{\isadigit{1}}{\isacharbraceright}{\kern0pt}{\isacharparenright}{\kern0pt}\ \isavar{{\isasymGamma}}{\isasymrbrakk}\ {\isasymLongrightarrow}\ \isaconst{prf{\isacharunderscore}{\kern0pt}derives{\isachardot}{\kern0pt}entails}\ {\isacharparenleft}{\kern0pt}\isaconst{sri{\isacharunderscore}{\kern0pt}host{\isachardot}{\kern0pt}sri{\isacharunderscore}{\kern0pt}derives}\ {\isacharbraceleft}{\kern0pt}{\isadigit{1}}{\isadigit{0}}{\isacharcomma}{\kern0pt}\ {\isadigit{1}}{\isadigit{1}}{\isacharbraceright}{\kern0pt}\ \isaconst{lvnAr}\ {\isacharparenleft}{\kern0pt}\isaconst{lvnAnte}\ \isaconst{lvnKU}\ \isaconst{lvnKH}{\isacharparenright}{\kern0pt}\ {\isacharparenleft}{\kern0pt}\isaconst{sri{\isacharunderscore}{\kern0pt}tab{\isachardot}{\kern0pt}sgf{\isacharunderscore}{\kern0pt}gfix}\ {\isacharbraceleft}{\kern0pt}{\isadigit{1}}{\isadigit{0}}{\isacharcomma}{\kern0pt}\ {\isadigit{1}}{\isadigit{1}}{\isacharbraceright}{\kern0pt}\ \isaconst{lvnAr}{\isacharparenright}{\kern0pt}\ {\isacharparenleft}{\kern0pt}{\isasymlambda}{\isacharunderscore}{\kern0pt}\ {\isacharunderscore}{\kern0pt}{\isachardot}{\kern0pt}\ {\isacharbrackleft}{\kern0pt}{\isacharbrackright}{\kern0pt}{\isacharparenright}{\kern0pt}{\isacharparenright}{\kern0pt}\ \isavar{{\isasymGamma}}\ {\isacharparenleft}{\kern0pt}\isaconst{lvnTO}\ \isaconst{lvnKU}\ \isaconst{lvnKH}\ {\isacharparenleft}{\kern0pt}\isactrlbold n\isavar{b}{\isacharparenright}{\kern0pt}\ \isactrlbold {\isasymcdot}\ \isaconst{tc{\isadigit{0}}{\isacharunderscore}{\kern0pt}W}\ \isaconst{tc{\isadigit{0}}{\isacharunderscore}{\kern0pt}cS}\ {\isacharparenleft}{\kern0pt}\isaconst{tc{\isadigit{0}}{\isacharunderscore}{\kern0pt}tc}\ {\isacharparenleft}{\kern0pt}\isactrlbold n\isavar{a}{\isacharparenright}{\kern0pt}\ \isaconst{tc{\isadigit{0}}{\isacharunderscore}{\kern0pt}cS}{\isacharparenright}{\kern0pt}{\isacharparenright}{\kern0pt}\ {\isasymand}\ \isaconst{prf{\isacharunderscore}{\kern0pt}derives{\isachardot}{\kern0pt}entails}\ {\isacharparenleft}{\kern0pt}\isaconst{sri{\isacharunderscore}{\kern0pt}host{\isachardot}{\kern0pt}sri{\isacharunderscore}{\kern0pt}derives}\ {\isacharbraceleft}{\kern0pt}{\isadigit{1}}{\isadigit{0}}{\isacharcomma}{\kern0pt}\ {\isadigit{1}}{\isadigit{1}}{\isacharbraceright}{\kern0pt}\ \isaconst{lvnAr}\ {\isacharparenleft}{\kern0pt}\isaconst{lvnAnte}\ \isaconst{lvnKU}\ \isaconst{lvnKH}{\isacharparenright}{\kern0pt}\ {\isacharparenleft}{\kern0pt}\isaconst{sri{\isacharunderscore}{\kern0pt}tab{\isachardot}{\kern0pt}sgf{\isacharunderscore}{\kern0pt}gfix}\ {\isacharbraceleft}{\kern0pt}{\isadigit{1}}{\isadigit{0}}{\isacharcomma}{\kern0pt}\ {\isadigit{1}}{\isadigit{1}}{\isacharbraceright}{\kern0pt}\ \isaconst{lvnAr}{\isacharparenright}{\kern0pt}\ {\isacharparenleft}{\kern0pt}{\isasymlambda}{\isacharunderscore}{\kern0pt}\ {\isacharunderscore}{\kern0pt}{\isachardot}{\kern0pt}\ {\isacharbrackleft}{\kern0pt}{\isacharbrackright}{\kern0pt}{\isacharparenright}{\kern0pt}{\isacharparenright}{\kern0pt}\ {\isacharparenleft}{\kern0pt}\isaconst{lvnTO}\ \isaconst{lvnKU}\ \isaconst{lvnKH}\ {\isacharparenleft}{\kern0pt}\isactrlbold n\isavar{a}{\isacharparenright}{\kern0pt}\ \isactrlbold {\isasymcdot}\ \isaconst{tc{\isadigit{0}}{\isacharunderscore}{\kern0pt}W}\ \isaconst{tc{\isadigit{0}}{\isacharunderscore}{\kern0pt}cS}\ {\isacharparenleft}{\kern0pt}\isaconst{tc{\isadigit{0}}{\isacharunderscore}{\kern0pt}tc}\ {\isacharparenleft}{\kern0pt}\isactrlbold n\isavar{a}{\isacharparenright}{\kern0pt}\ \isaconst{tc{\isadigit{0}}{\isacharunderscore}{\kern0pt}cS}{\isacharparenright}{\kern0pt}\ {\isasymtriangleright}\ \isavar{{\isasymGamma}}{\isacharparenright}{\kern0pt}\ \isaconst{tc{\isadigit{0}}{\isacharunderscore}{\kern0pt}bot}}%
}%
\SNIP{SIGA-Paper-Statements:thm:tcs-down-cnf-0}{%
\isakeywordONE{thm}\isamarkupfalse%
\ tcs{\isacharunderscore}{\kern0pt}down{\isacharunderscore}{\kern0pt}cnf%
\isanewline%
}%
\SNIP{SIGA-Paper-Statements:thm:tcs-down-cnf-1}{%
\isa{{\isasymlbrakk}\isaconst{sri{\isacharunderscore}{\kern0pt}cnf{\isacharunderscore}{\kern0pt}lt}\ \isavar{a}\ \isavar{b}{\isacharsemicolon}{\kern0pt}\ \isaconst{wfcW}\ {\isacharparenleft}{\kern0pt}\isaconst{wftx}\ {\isacharbraceleft}{\kern0pt}{\isadigit{1}}{\isadigit{0}}{\isacharcomma}{\kern0pt}\ {\isadigit{1}}{\isadigit{1}}{\isacharbraceright}{\kern0pt}{\isacharparenright}{\kern0pt}\ \isavar{{\isasymGamma}}{\isasymrbrakk}\ {\isasymLongrightarrow}\ \isaconst{prf{\isacharunderscore}{\kern0pt}derives{\isachardot}{\kern0pt}entails}\ {\isacharparenleft}{\kern0pt}\isaconst{sri{\isacharunderscore}{\kern0pt}host{\isachardot}{\kern0pt}sri{\isacharunderscore}{\kern0pt}derives}\ {\isacharbraceleft}{\kern0pt}{\isadigit{1}}{\isadigit{0}}{\isacharcomma}{\kern0pt}\ {\isadigit{1}}{\isadigit{1}}{\isacharbraceright}{\kern0pt}\ \isaconst{lvnAr}\ {\isacharparenleft}{\kern0pt}\isaconst{lvgAnte}\ \isaconst{sri{\isacharunderscore}{\kern0pt}cnfR}\ {\isacharparenleft}{\kern0pt}\isaconst{lvgKU}\ \isaconst{sri{\isacharunderscore}{\kern0pt}cnfR}{\isacharparenright}{\kern0pt}\ {\isacharparenleft}{\kern0pt}\isaconst{lvgKH}\ \isaconst{sri{\isacharunderscore}{\kern0pt}cnfR}{\isacharparenright}{\kern0pt}{\isacharparenright}{\kern0pt}\ {\isacharparenleft}{\kern0pt}\isaconst{sri{\isacharunderscore}{\kern0pt}tab{\isachardot}{\kern0pt}sgf{\isacharunderscore}{\kern0pt}gfix}\ {\isacharbraceleft}{\kern0pt}{\isadigit{1}}{\isadigit{0}}{\isacharcomma}{\kern0pt}\ {\isadigit{1}}{\isadigit{1}}{\isacharbraceright}{\kern0pt}\ \isaconst{lvnAr}{\isacharparenright}{\kern0pt}\ {\isacharparenleft}{\kern0pt}{\isasymlambda}{\isacharunderscore}{\kern0pt}\ {\isacharunderscore}{\kern0pt}{\isachardot}{\kern0pt}\ {\isacharbrackleft}{\kern0pt}{\isacharbrackright}{\kern0pt}{\isacharparenright}{\kern0pt}{\isacharparenright}{\kern0pt}\ \isavar{{\isasymGamma}}\ {\isacharparenleft}{\kern0pt}\isaconst{lvgTO}\ \isaconst{sri{\isacharunderscore}{\kern0pt}cnfR}\ {\isacharparenleft}{\kern0pt}\isaconst{lvgKU}\ \isaconst{sri{\isacharunderscore}{\kern0pt}cnfR}{\isacharparenright}{\kern0pt}\ {\isacharparenleft}{\kern0pt}\isaconst{lvgKH}\ \isaconst{sri{\isacharunderscore}{\kern0pt}cnfR}{\isacharparenright}{\kern0pt}\ {\isacharparenleft}{\kern0pt}\isactrlbold n\isavar{b}{\isacharparenright}{\kern0pt}\ \isactrlbold {\isasymcdot}\ \isaconst{tc{\isadigit{0}}{\isacharunderscore}{\kern0pt}W}\ \isaconst{tc{\isadigit{0}}{\isacharunderscore}{\kern0pt}cS}\ {\isacharparenleft}{\kern0pt}\isaconst{tc{\isadigit{0}}{\isacharunderscore}{\kern0pt}tc}\ {\isacharparenleft}{\kern0pt}\isactrlbold n\isavar{a}{\isacharparenright}{\kern0pt}\ \isaconst{tc{\isadigit{0}}{\isacharunderscore}{\kern0pt}cS}{\isacharparenright}{\kern0pt}{\isacharparenright}{\kern0pt}\ {\isasymand}\ \isaconst{prf{\isacharunderscore}{\kern0pt}derives{\isachardot}{\kern0pt}entails}\ {\isacharparenleft}{\kern0pt}\isaconst{sri{\isacharunderscore}{\kern0pt}host{\isachardot}{\kern0pt}sri{\isacharunderscore}{\kern0pt}derives}\ {\isacharbraceleft}{\kern0pt}{\isadigit{1}}{\isadigit{0}}{\isacharcomma}{\kern0pt}\ {\isadigit{1}}{\isadigit{1}}{\isacharbraceright}{\kern0pt}\ \isaconst{lvnAr}\ {\isacharparenleft}{\kern0pt}\isaconst{lvgAnte}\ \isaconst{sri{\isacharunderscore}{\kern0pt}cnfR}\ {\isacharparenleft}{\kern0pt}\isaconst{lvgKU}\ \isaconst{sri{\isacharunderscore}{\kern0pt}cnfR}{\isacharparenright}{\kern0pt}\ {\isacharparenleft}{\kern0pt}\isaconst{lvgKH}\ \isaconst{sri{\isacharunderscore}{\kern0pt}cnfR}{\isacharparenright}{\kern0pt}{\isacharparenright}{\kern0pt}\ {\isacharparenleft}{\kern0pt}\isaconst{sri{\isacharunderscore}{\kern0pt}tab{\isachardot}{\kern0pt}sgf{\isacharunderscore}{\kern0pt}gfix}\ {\isacharbraceleft}{\kern0pt}{\isadigit{1}}{\isadigit{0}}{\isacharcomma}{\kern0pt}\ {\isadigit{1}}{\isadigit{1}}{\isacharbraceright}{\kern0pt}\ \isaconst{lvnAr}{\isacharparenright}{\kern0pt}\ {\isacharparenleft}{\kern0pt}{\isasymlambda}{\isacharunderscore}{\kern0pt}\ {\isacharunderscore}{\kern0pt}{\isachardot}{\kern0pt}\ {\isacharbrackleft}{\kern0pt}{\isacharbrackright}{\kern0pt}{\isacharparenright}{\kern0pt}{\isacharparenright}{\kern0pt}\ {\isacharparenleft}{\kern0pt}\isaconst{lvgTO}\ \isaconst{sri{\isacharunderscore}{\kern0pt}cnfR}\ {\isacharparenleft}{\kern0pt}\isaconst{lvgKU}\ \isaconst{sri{\isacharunderscore}{\kern0pt}cnfR}{\isacharparenright}{\kern0pt}\ {\isacharparenleft}{\kern0pt}\isaconst{lvgKH}\ \isaconst{sri{\isacharunderscore}{\kern0pt}cnfR}{\isacharparenright}{\kern0pt}\ {\isacharparenleft}{\kern0pt}\isactrlbold n\isavar{a}{\isacharparenright}{\kern0pt}\ \isactrlbold {\isasymcdot}\ \isaconst{tc{\isadigit{0}}{\isacharunderscore}{\kern0pt}W}\ \isaconst{tc{\isadigit{0}}{\isacharunderscore}{\kern0pt}cS}\ {\isacharparenleft}{\kern0pt}\isaconst{tc{\isadigit{0}}{\isacharunderscore}{\kern0pt}tc}\ {\isacharparenleft}{\kern0pt}\isactrlbold n\isavar{a}{\isacharparenright}{\kern0pt}\ \isaconst{tc{\isadigit{0}}{\isacharunderscore}{\kern0pt}cS}{\isacharparenright}{\kern0pt}\ {\isasymtriangleright}\ \isavar{{\isasymGamma}}{\isacharparenright}{\kern0pt}\ \isaconst{tc{\isadigit{0}}{\isacharunderscore}{\kern0pt}bot}}%
}%
\SNIP{SIGA-Paper-Statements:thm:tcs-down-fin-om-0}{%
\isakeywordONE{thm}\isamarkupfalse%
\ tcs{\isacharunderscore}{\kern0pt}down{\isacharunderscore}{\kern0pt}fin{\isacharunderscore}{\kern0pt}om%
\isanewline%
}%
\SNIP{SIGA-Paper-Statements:thm:tcs-down-fin-om-1}{%
\isa{\isaconst{wfcW}\ {\isacharparenleft}{\kern0pt}\isaconst{wftx}\ {\isacharbraceleft}{\kern0pt}{\isadigit{1}}{\isadigit{0}}{\isacharcomma}{\kern0pt}\ {\isadigit{1}}{\isadigit{1}}{\isacharbraceright}{\kern0pt}{\isacharparenright}{\kern0pt}\ \isavar{{\isasymGamma}}\ {\isasymLongrightarrow}\ \isaconst{prf{\isacharunderscore}{\kern0pt}derives{\isachardot}{\kern0pt}entails}\ {\isacharparenleft}{\kern0pt}\isaconst{sri{\isacharunderscore}{\kern0pt}host{\isachardot}{\kern0pt}sri{\isacharunderscore}{\kern0pt}derives}\ {\isacharbraceleft}{\kern0pt}{\isadigit{1}}{\isadigit{0}}{\isacharcomma}{\kern0pt}\ {\isadigit{1}}{\isadigit{1}}{\isacharbraceright}{\kern0pt}\ \isaconst{lvnAr}\ {\isacharparenleft}{\kern0pt}\isaconst{lvgAnte}\ \isaconst{sri{\isacharunderscore}{\kern0pt}cnfR}\ {\isacharparenleft}{\kern0pt}\isaconst{lvgKU}\ \isaconst{sri{\isacharunderscore}{\kern0pt}cnfR}{\isacharparenright}{\kern0pt}\ {\isacharparenleft}{\kern0pt}\isaconst{lvgKH}\ \isaconst{sri{\isacharunderscore}{\kern0pt}cnfR}{\isacharparenright}{\kern0pt}{\isacharparenright}{\kern0pt}\ {\isacharparenleft}{\kern0pt}\isaconst{sri{\isacharunderscore}{\kern0pt}tab{\isachardot}{\kern0pt}sgf{\isacharunderscore}{\kern0pt}gfix}\ {\isacharbraceleft}{\kern0pt}{\isadigit{1}}{\isadigit{0}}{\isacharcomma}{\kern0pt}\ {\isadigit{1}}{\isadigit{1}}{\isacharbraceright}{\kern0pt}\ \isaconst{lvnAr}{\isacharparenright}{\kern0pt}\ {\isacharparenleft}{\kern0pt}{\isasymlambda}{\isacharunderscore}{\kern0pt}\ {\isacharunderscore}{\kern0pt}{\isachardot}{\kern0pt}\ {\isacharbrackleft}{\kern0pt}{\isacharbrackright}{\kern0pt}{\isacharparenright}{\kern0pt}{\isacharparenright}{\kern0pt}\ \isavar{{\isasymGamma}}\ {\isacharparenleft}{\kern0pt}\isaconst{lvgTO}\ \isaconst{sri{\isacharunderscore}{\kern0pt}cnfR}\ {\isacharparenleft}{\kern0pt}\isaconst{lvgKU}\ \isaconst{sri{\isacharunderscore}{\kern0pt}cnfR}{\isacharparenright}{\kern0pt}\ {\isacharparenleft}{\kern0pt}\isaconst{lvgKH}\ \isaconst{sri{\isacharunderscore}{\kern0pt}cnfR}{\isacharparenright}{\kern0pt}\ {\isacharparenleft}{\kern0pt}\isactrlbold n\isaconst{veb{\isacharunderscore}{\kern0pt}code}\ {\isacharparenleft}{\kern0pt}\isaconst{VPhi}\ \isaconst{VZ}\ {\isacharparenleft}{\kern0pt}\isaconst{vfin}\ {\isadigit{1}}{\isacharparenright}{\kern0pt}\ \isaconst{VZ}{\isacharparenright}{\kern0pt}{\isacharparenright}{\kern0pt}\ \isactrlbold {\isasymcdot}\ \isaconst{tc{\isadigit{0}}{\isacharunderscore}{\kern0pt}W}\ \isaconst{tc{\isadigit{0}}{\isacharunderscore}{\kern0pt}cS}\ {\isacharparenleft}{\kern0pt}\isaconst{tc{\isadigit{0}}{\isacharunderscore}{\kern0pt}tc}\ {\isacharparenleft}{\kern0pt}\isactrlbold n\isaconst{veb{\isacharunderscore}{\kern0pt}code}\ {\isacharparenleft}{\kern0pt}\isaconst{vfin}\ \isavar{n}{\isacharparenright}{\kern0pt}{\isacharparenright}{\kern0pt}\ \isaconst{tc{\isadigit{0}}{\isacharunderscore}{\kern0pt}cS}{\isacharparenright}{\kern0pt}{\isacharparenright}{\kern0pt}\ {\isasymand}\ \isaconst{prf{\isacharunderscore}{\kern0pt}derives{\isachardot}{\kern0pt}entails}\ {\isacharparenleft}{\kern0pt}\isaconst{sri{\isacharunderscore}{\kern0pt}host{\isachardot}{\kern0pt}sri{\isacharunderscore}{\kern0pt}derives}\ {\isacharbraceleft}{\kern0pt}{\isadigit{1}}{\isadigit{0}}{\isacharcomma}{\kern0pt}\ {\isadigit{1}}{\isadigit{1}}{\isacharbraceright}{\kern0pt}\ \isaconst{lvnAr}\ {\isacharparenleft}{\kern0pt}\isaconst{lvgAnte}\ \isaconst{sri{\isacharunderscore}{\kern0pt}cnfR}\ {\isacharparenleft}{\kern0pt}\isaconst{lvgKU}\ \isaconst{sri{\isacharunderscore}{\kern0pt}cnfR}{\isacharparenright}{\kern0pt}\ {\isacharparenleft}{\kern0pt}\isaconst{lvgKH}\ \isaconst{sri{\isacharunderscore}{\kern0pt}cnfR}{\isacharparenright}{\kern0pt}{\isacharparenright}{\kern0pt}\ {\isacharparenleft}{\kern0pt}\isaconst{sri{\isacharunderscore}{\kern0pt}tab{\isachardot}{\kern0pt}sgf{\isacharunderscore}{\kern0pt}gfix}\ {\isacharbraceleft}{\kern0pt}{\isadigit{1}}{\isadigit{0}}{\isacharcomma}{\kern0pt}\ {\isadigit{1}}{\isadigit{1}}{\isacharbraceright}{\kern0pt}\ \isaconst{lvnAr}{\isacharparenright}{\kern0pt}\ {\isacharparenleft}{\kern0pt}{\isasymlambda}{\isacharunderscore}{\kern0pt}\ {\isacharunderscore}{\kern0pt}{\isachardot}{\kern0pt}\ {\isacharbrackleft}{\kern0pt}{\isacharbrackright}{\kern0pt}{\isacharparenright}{\kern0pt}{\isacharparenright}{\kern0pt}\ {\isacharparenleft}{\kern0pt}\isaconst{lvgTO}\ \isaconst{sri{\isacharunderscore}{\kern0pt}cnfR}\ {\isacharparenleft}{\kern0pt}\isaconst{lvgKU}\ \isaconst{sri{\isacharunderscore}{\kern0pt}cnfR}{\isacharparenright}{\kern0pt}\ {\isacharparenleft}{\kern0pt}\isaconst{lvgKH}\ \isaconst{sri{\isacharunderscore}{\kern0pt}cnfR}{\isacharparenright}{\kern0pt}\ {\isacharparenleft}{\kern0pt}\isactrlbold n\isaconst{veb{\isacharunderscore}{\kern0pt}code}\ {\isacharparenleft}{\kern0pt}\isaconst{vfin}\ \isavar{n}{\isacharparenright}{\kern0pt}{\isacharparenright}{\kern0pt}\ \isactrlbold {\isasymcdot}\ \isaconst{tc{\isadigit{0}}{\isacharunderscore}{\kern0pt}W}\ \isaconst{tc{\isadigit{0}}{\isacharunderscore}{\kern0pt}cS}\ {\isacharparenleft}{\kern0pt}\isaconst{tc{\isadigit{0}}{\isacharunderscore}{\kern0pt}tc}\ {\isacharparenleft}{\kern0pt}\isactrlbold n\isaconst{veb{\isacharunderscore}{\kern0pt}code}\ {\isacharparenleft}{\kern0pt}\isaconst{vfin}\ \isavar{n}{\isacharparenright}{\kern0pt}{\isacharparenright}{\kern0pt}\ \isaconst{tc{\isadigit{0}}{\isacharunderscore}{\kern0pt}cS}{\isacharparenright}{\kern0pt}\ {\isasymtriangleright}\ \isavar{{\isasymGamma}}{\isacharparenright}{\kern0pt}\ \isaconst{tc{\isadigit{0}}{\isacharunderscore}{\kern0pt}bot}}%
}%
\SNIP{SIGA-Paper-Statements:thm:tcs-down-om-om1-0}{%
\isakeywordONE{thm}\isamarkupfalse%
\ tcs{\isacharunderscore}{\kern0pt}down{\isacharunderscore}{\kern0pt}om{\isacharunderscore}{\kern0pt}om{\isadigit{1}}%
\isanewline%
}%
\SNIP{SIGA-Paper-Statements:thm:tcs-down-om-om1-1}{%
\isa{\isaconst{wfcW}\ {\isacharparenleft}{\kern0pt}\isaconst{wftx}\ {\isacharbraceleft}{\kern0pt}{\isadigit{1}}{\isadigit{0}}{\isacharcomma}{\kern0pt}\ {\isadigit{1}}{\isadigit{1}}{\isacharbraceright}{\kern0pt}{\isacharparenright}{\kern0pt}\ \isavar{{\isasymGamma}}\ {\isasymLongrightarrow}\ \isaconst{prf{\isacharunderscore}{\kern0pt}derives{\isachardot}{\kern0pt}entails}\ {\isacharparenleft}{\kern0pt}\isaconst{sri{\isacharunderscore}{\kern0pt}host{\isachardot}{\kern0pt}sri{\isacharunderscore}{\kern0pt}derives}\ {\isacharbraceleft}{\kern0pt}{\isadigit{1}}{\isadigit{0}}{\isacharcomma}{\kern0pt}\ {\isadigit{1}}{\isadigit{1}}{\isacharbraceright}{\kern0pt}\ \isaconst{lvnAr}\ {\isacharparenleft}{\kern0pt}\isaconst{lvgAnte}\ \isaconst{sri{\isacharunderscore}{\kern0pt}cnfR}\ {\isacharparenleft}{\kern0pt}\isaconst{lvgKU}\ \isaconst{sri{\isacharunderscore}{\kern0pt}cnfR}{\isacharparenright}{\kern0pt}\ {\isacharparenleft}{\kern0pt}\isaconst{lvgKH}\ \isaconst{sri{\isacharunderscore}{\kern0pt}cnfR}{\isacharparenright}{\kern0pt}{\isacharparenright}{\kern0pt}\ {\isacharparenleft}{\kern0pt}\isaconst{sri{\isacharunderscore}{\kern0pt}tab{\isachardot}{\kern0pt}sgf{\isacharunderscore}{\kern0pt}gfix}\ {\isacharbraceleft}{\kern0pt}{\isadigit{1}}{\isadigit{0}}{\isacharcomma}{\kern0pt}\ {\isadigit{1}}{\isadigit{1}}{\isacharbraceright}{\kern0pt}\ \isaconst{lvnAr}{\isacharparenright}{\kern0pt}\ {\isacharparenleft}{\kern0pt}{\isasymlambda}{\isacharunderscore}{\kern0pt}\ {\isacharunderscore}{\kern0pt}{\isachardot}{\kern0pt}\ {\isacharbrackleft}{\kern0pt}{\isacharbrackright}{\kern0pt}{\isacharparenright}{\kern0pt}{\isacharparenright}{\kern0pt}\ \isavar{{\isasymGamma}}\ {\isacharparenleft}{\kern0pt}\isaconst{lvgTO}\ \isaconst{sri{\isacharunderscore}{\kern0pt}cnfR}\ {\isacharparenleft}{\kern0pt}\isaconst{lvgKU}\ \isaconst{sri{\isacharunderscore}{\kern0pt}cnfR}{\isacharparenright}{\kern0pt}\ {\isacharparenleft}{\kern0pt}\isaconst{lvgKH}\ \isaconst{sri{\isacharunderscore}{\kern0pt}cnfR}{\isacharparenright}{\kern0pt}\ {\isacharparenleft}{\kern0pt}\isactrlbold n\isaconst{veb{\isacharunderscore}{\kern0pt}code}\ {\isacharparenleft}{\kern0pt}\isaconst{VPhi}\ \isaconst{VZ}\ {\isacharparenleft}{\kern0pt}\isaconst{vfin}\ {\isadigit{1}}{\isacharparenright}{\kern0pt}\ {\isacharparenleft}{\kern0pt}\isaconst{vfin}\ {\isadigit{1}}{\isacharparenright}{\kern0pt}{\isacharparenright}{\kern0pt}{\isacharparenright}{\kern0pt}\ \isactrlbold {\isasymcdot}\ \isaconst{tc{\isadigit{0}}{\isacharunderscore}{\kern0pt}W}\ \isaconst{tc{\isadigit{0}}{\isacharunderscore}{\kern0pt}cS}\ {\isacharparenleft}{\kern0pt}\isaconst{tc{\isadigit{0}}{\isacharunderscore}{\kern0pt}tc}\ {\isacharparenleft}{\kern0pt}\isactrlbold n\isaconst{veb{\isacharunderscore}{\kern0pt}code}\ {\isacharparenleft}{\kern0pt}\isaconst{VPhi}\ \isaconst{VZ}\ {\isacharparenleft}{\kern0pt}\isaconst{vfin}\ {\isadigit{1}}{\isacharparenright}{\kern0pt}\ \isaconst{VZ}{\isacharparenright}{\kern0pt}{\isacharparenright}{\kern0pt}\ \isaconst{tc{\isadigit{0}}{\isacharunderscore}{\kern0pt}cS}{\isacharparenright}{\kern0pt}{\isacharparenright}{\kern0pt}\ {\isasymand}\ \isaconst{prf{\isacharunderscore}{\kern0pt}derives{\isachardot}{\kern0pt}entails}\ {\isacharparenleft}{\kern0pt}\isaconst{sri{\isacharunderscore}{\kern0pt}host{\isachardot}{\kern0pt}sri{\isacharunderscore}{\kern0pt}derives}\ {\isacharbraceleft}{\kern0pt}{\isadigit{1}}{\isadigit{0}}{\isacharcomma}{\kern0pt}\ {\isadigit{1}}{\isadigit{1}}{\isacharbraceright}{\kern0pt}\ \isaconst{lvnAr}\ {\isacharparenleft}{\kern0pt}\isaconst{lvgAnte}\ \isaconst{sri{\isacharunderscore}{\kern0pt}cnfR}\ {\isacharparenleft}{\kern0pt}\isaconst{lvgKU}\ \isaconst{sri{\isacharunderscore}{\kern0pt}cnfR}{\isacharparenright}{\kern0pt}\ {\isacharparenleft}{\kern0pt}\isaconst{lvgKH}\ \isaconst{sri{\isacharunderscore}{\kern0pt}cnfR}{\isacharparenright}{\kern0pt}{\isacharparenright}{\kern0pt}\ {\isacharparenleft}{\kern0pt}\isaconst{sri{\isacharunderscore}{\kern0pt}tab{\isachardot}{\kern0pt}sgf{\isacharunderscore}{\kern0pt}gfix}\ {\isacharbraceleft}{\kern0pt}{\isadigit{1}}{\isadigit{0}}{\isacharcomma}{\kern0pt}\ {\isadigit{1}}{\isadigit{1}}{\isacharbraceright}{\kern0pt}\ \isaconst{lvnAr}{\isacharparenright}{\kern0pt}\ {\isacharparenleft}{\kern0pt}{\isasymlambda}{\isacharunderscore}{\kern0pt}\ {\isacharunderscore}{\kern0pt}{\isachardot}{\kern0pt}\ {\isacharbrackleft}{\kern0pt}{\isacharbrackright}{\kern0pt}{\isacharparenright}{\kern0pt}{\isacharparenright}{\kern0pt}\ {\isacharparenleft}{\kern0pt}\isaconst{lvgTO}\ \isaconst{sri{\isacharunderscore}{\kern0pt}cnfR}\ {\isacharparenleft}{\kern0pt}\isaconst{lvgKU}\ \isaconst{sri{\isacharunderscore}{\kern0pt}cnfR}{\isacharparenright}{\kern0pt}\ {\isacharparenleft}{\kern0pt}\isaconst{lvgKH}\ \isaconst{sri{\isacharunderscore}{\kern0pt}cnfR}{\isacharparenright}{\kern0pt}\ {\isacharparenleft}{\kern0pt}\isactrlbold n\isaconst{veb{\isacharunderscore}{\kern0pt}code}\ {\isacharparenleft}{\kern0pt}\isaconst{VPhi}\ \isaconst{VZ}\ {\isacharparenleft}{\kern0pt}\isaconst{vfin}\ {\isadigit{1}}{\isacharparenright}{\kern0pt}\ \isaconst{VZ}{\isacharparenright}{\kern0pt}{\isacharparenright}{\kern0pt}\ \isactrlbold {\isasymcdot}\ \isaconst{tc{\isadigit{0}}{\isacharunderscore}{\kern0pt}W}\ \isaconst{tc{\isadigit{0}}{\isacharunderscore}{\kern0pt}cS}\ {\isacharparenleft}{\kern0pt}\isaconst{tc{\isadigit{0}}{\isacharunderscore}{\kern0pt}tc}\ {\isacharparenleft}{\kern0pt}\isactrlbold n\isaconst{veb{\isacharunderscore}{\kern0pt}code}\ {\isacharparenleft}{\kern0pt}\isaconst{VPhi}\ \isaconst{VZ}\ {\isacharparenleft}{\kern0pt}\isaconst{vfin}\ {\isadigit{1}}{\isacharparenright}{\kern0pt}\ \isaconst{VZ}{\isacharparenright}{\kern0pt}{\isacharparenright}{\kern0pt}\ \isaconst{tc{\isadigit{0}}{\isacharunderscore}{\kern0pt}cS}{\isacharparenright}{\kern0pt}\ {\isasymtriangleright}\ \isavar{{\isasymGamma}}{\isacharparenright}{\kern0pt}\ \isaconst{tc{\isadigit{0}}{\isacharunderscore}{\kern0pt}bot}}%
}%
\SNIP{SIGA-Paper-Statements:context:lvg0+5-0}{%
\isakeywordONE{context}\isamarkupfalse%
\ lvg{\isadigit{0}}%
}%
\SNIP{SIGA-Paper-Statements:thm:lvp-RIiOg+1-0}{%
\isakeywordONE{thm}\isamarkupfalse%
\ lvp{\isacharunderscore}{\kern0pt}RIiOg%
\isanewline%
}%
\SNIP{SIGA-Paper-Statements:thm:lvp-RIiOg+1-1}{%
\isa{{\isasymlbrakk}\isaconst{lvg{\isadigit{0}}}\ \isavar{Rv}\ \isavar{Ltv}{\isacharsemicolon}{\kern0pt}\ \isaconst{wft}\ \isavar{u}{\isacharsemicolon}{\kern0pt}\ \isaconst{wft}\ \isavar{C}{\isacharsemicolon}{\kern0pt}\ \isaconst{prf{\isacharunderscore}{\kern0pt}derives{\isachardot}{\kern0pt}entails}\ {\isacharparenleft}{\kern0pt}\isaconst{sri{\isacharunderscore}{\kern0pt}host{\isachardot}{\kern0pt}sri{\isacharunderscore}{\kern0pt}derives}\ {\isacharbraceleft}{\kern0pt}{\isadigit{1}}{\isadigit{0}}{\isacharcomma}{\kern0pt}\ {\isadigit{1}}{\isadigit{1}}{\isacharbraceright}{\kern0pt}\ \isaconst{lvnAr}\ {\isacharparenleft}{\kern0pt}\isaconst{lvgAnte}\ \isavar{Rv}\ {\isacharparenleft}{\kern0pt}\isaconst{lvgKU}\ \isavar{Rv}{\isacharparenright}{\kern0pt}\ {\isacharparenleft}{\kern0pt}\isaconst{lvgKH}\ \isavar{Rv}{\isacharparenright}{\kern0pt}{\isacharparenright}{\kern0pt}\ {\isacharparenleft}{\kern0pt}\isaconst{sri{\isacharunderscore}{\kern0pt}tab{\isachardot}{\kern0pt}sgf{\isacharunderscore}{\kern0pt}gfix}\ {\isacharbraceleft}{\kern0pt}{\isadigit{1}}{\isadigit{0}}{\isacharcomma}{\kern0pt}\ {\isadigit{1}}{\isadigit{1}}{\isacharbraceright}{\kern0pt}\ \isaconst{lvnAr}{\isacharparenright}{\kern0pt}\ {\isacharparenleft}{\kern0pt}{\isasymlambda}{\isacharunderscore}{\kern0pt}\ {\isacharunderscore}{\kern0pt}{\isachardot}{\kern0pt}\ {\isacharbrackleft}{\kern0pt}{\isacharbrackright}{\kern0pt}{\isacharparenright}{\kern0pt}{\isacharparenright}{\kern0pt}\ \isavar{{\isasymDelta}}\ {\isacharparenleft}{\kern0pt}\isavar{C}\ \isactrlbold N{\isacharparenright}{\kern0pt}{\isacharsemicolon}{\kern0pt}\ \isaconst{wfcW}\ {\isacharparenleft}{\kern0pt}\isaconst{wftx}\ {\isacharbraceleft}{\kern0pt}{\isadigit{1}}{\isadigit{0}}{\isacharcomma}{\kern0pt}\ {\isadigit{1}}{\isadigit{1}}{\isacharbraceright}{\kern0pt}{\isacharparenright}{\kern0pt}\ \isavar{{\isasymDelta}}{\isacharsemicolon}{\kern0pt}\ \isaconst{wft}\ \isavar{w}{\isacharsemicolon}{\kern0pt}\ \isaconst{wft}\ \isavar{x}{\isacharsemicolon}{\kern0pt}\ \isaconst{wft}\ \isavar{y}{\isacharsemicolon}{\kern0pt}\ \isaconst{prf{\isacharunderscore}{\kern0pt}derives{\isachardot}{\kern0pt}entails}\ {\isacharparenleft}{\kern0pt}\isaconst{sri{\isacharunderscore}{\kern0pt}host{\isachardot}{\kern0pt}sri{\isacharunderscore}{\kern0pt}derives}\ {\isacharbraceleft}{\kern0pt}{\isadigit{1}}{\isadigit{0}}{\isacharcomma}{\kern0pt}\ {\isadigit{1}}{\isadigit{1}}{\isacharbraceright}{\kern0pt}\ \isaconst{lvnAr}\ {\isacharparenleft}{\kern0pt}\isaconst{lvgAnte}\ \isavar{Rv}\ {\isacharparenleft}{\kern0pt}\isaconst{lvgKU}\ \isavar{Rv}{\isacharparenright}{\kern0pt}\ {\isacharparenleft}{\kern0pt}\isaconst{lvgKH}\ \isavar{Rv}{\isacharparenright}{\kern0pt}{\isacharparenright}{\kern0pt}\ {\isacharparenleft}{\kern0pt}\isaconst{sri{\isacharunderscore}{\kern0pt}tab{\isachardot}{\kern0pt}sgf{\isacharunderscore}{\kern0pt}gfix}\ {\isacharbraceleft}{\kern0pt}{\isadigit{1}}{\isadigit{0}}{\isacharcomma}{\kern0pt}\ {\isadigit{1}}{\isadigit{1}}{\isacharbraceright}{\kern0pt}\ \isaconst{lvnAr}{\isacharparenright}{\kern0pt}\ {\isacharparenleft}{\kern0pt}{\isasymlambda}{\isacharunderscore}{\kern0pt}\ {\isacharunderscore}{\kern0pt}{\isachardot}{\kern0pt}\ {\isacharbrackleft}{\kern0pt}{\isacharbrackright}{\kern0pt}{\isacharparenright}{\kern0pt}{\isacharparenright}{\kern0pt}\ \isavar{{\isasymDelta}}\ {\isacharparenleft}{\kern0pt}\isavar{w}\ \isactrlbold N{\isacharparenright}{\kern0pt}{\isacharsemicolon}{\kern0pt}\ \isaconst{prf{\isacharunderscore}{\kern0pt}derives{\isachardot}{\kern0pt}entails}\ {\isacharparenleft}{\kern0pt}\isaconst{sri{\isacharunderscore}{\kern0pt}host{\isachardot}{\kern0pt}sri{\isacharunderscore}{\kern0pt}derives}\ {\isacharbraceleft}{\kern0pt}{\isadigit{1}}{\isadigit{0}}{\isacharcomma}{\kern0pt}\ {\isadigit{1}}{\isadigit{1}}{\isacharbraceright}{\kern0pt}\ \isaconst{lvnAr}\ {\isacharparenleft}{\kern0pt}\isaconst{lvgAnte}\ \isavar{Rv}\ {\isacharparenleft}{\kern0pt}\isaconst{lvgKU}\ \isavar{Rv}{\isacharparenright}{\kern0pt}\ {\isacharparenleft}{\kern0pt}\isaconst{lvgKH}\ \isavar{Rv}{\isacharparenright}{\kern0pt}{\isacharparenright}{\kern0pt}\ {\isacharparenleft}{\kern0pt}\isaconst{sri{\isacharunderscore}{\kern0pt}tab{\isachardot}{\kern0pt}sgf{\isacharunderscore}{\kern0pt}gfix}\ {\isacharbraceleft}{\kern0pt}{\isadigit{1}}{\isadigit{0}}{\isacharcomma}{\kern0pt}\ {\isadigit{1}}{\isadigit{1}}{\isacharbraceright}{\kern0pt}\ \isaconst{lvnAr}{\isacharparenright}{\kern0pt}\ {\isacharparenleft}{\kern0pt}{\isasymlambda}{\isacharunderscore}{\kern0pt}\ {\isacharunderscore}{\kern0pt}{\isachardot}{\kern0pt}\ {\isacharbrackleft}{\kern0pt}{\isacharbrackright}{\kern0pt}{\isacharparenright}{\kern0pt}{\isacharparenright}{\kern0pt}\ \isavar{{\isasymDelta}}\ {\isacharparenleft}{\kern0pt}\isavar{x}\ \isactrlbold N{\isacharparenright}{\kern0pt}{\isacharsemicolon}{\kern0pt}\ \isaconst{prf{\isacharunderscore}{\kern0pt}derives{\isachardot}{\kern0pt}entails}\ {\isacharparenleft}{\kern0pt}\isaconst{sri{\isacharunderscore}{\kern0pt}host{\isachardot}{\kern0pt}sri{\isacharunderscore}{\kern0pt}derives}\ {\isacharbraceleft}{\kern0pt}{\isadigit{1}}{\isadigit{0}}{\isacharcomma}{\kern0pt}\ {\isadigit{1}}{\isadigit{1}}{\isacharbraceright}{\kern0pt}\ \isaconst{lvnAr}\ {\isacharparenleft}{\kern0pt}\isaconst{lvgAnte}\ \isavar{Rv}\ {\isacharparenleft}{\kern0pt}\isaconst{lvgKU}\ \isavar{Rv}{\isacharparenright}{\kern0pt}\ {\isacharparenleft}{\kern0pt}\isaconst{lvgKH}\ \isavar{Rv}{\isacharparenright}{\kern0pt}{\isacharparenright}{\kern0pt}\ {\isacharparenleft}{\kern0pt}\isaconst{sri{\isacharunderscore}{\kern0pt}tab{\isachardot}{\kern0pt}sgf{\isacharunderscore}{\kern0pt}gfix}\ {\isacharbraceleft}{\kern0pt}{\isadigit{1}}{\isadigit{0}}{\isacharcomma}{\kern0pt}\ {\isadigit{1}}{\isadigit{1}}{\isacharbraceright}{\kern0pt}\ \isaconst{lvnAr}{\isacharparenright}{\kern0pt}\ {\isacharparenleft}{\kern0pt}{\isasymlambda}{\isacharunderscore}{\kern0pt}\ {\isacharunderscore}{\kern0pt}{\isachardot}{\kern0pt}\ {\isacharbrackleft}{\kern0pt}{\isacharbrackright}{\kern0pt}{\isacharparenright}{\kern0pt}{\isacharparenright}{\kern0pt}\ \isavar{{\isasymDelta}}\ {\isacharparenleft}{\kern0pt}\isavar{y}\ \isactrlbold N{\isacharparenright}{\kern0pt}{\isacharsemicolon}{\kern0pt}\ \isaconst{prf{\isacharunderscore}{\kern0pt}derives{\isachardot}{\kern0pt}entails}\ {\isacharparenleft}{\kern0pt}\isaconst{sri{\isacharunderscore}{\kern0pt}host{\isachardot}{\kern0pt}sri{\isacharunderscore}{\kern0pt}derives}\ {\isacharbraceleft}{\kern0pt}{\isadigit{1}}{\isadigit{0}}{\isacharcomma}{\kern0pt}\ {\isadigit{1}}{\isadigit{1}}{\isacharbraceright}{\kern0pt}\ \isaconst{lvnAr}\ {\isacharparenleft}{\kern0pt}\isaconst{lvgAnte}\ \isavar{Rv}\ {\isacharparenleft}{\kern0pt}\isaconst{lvgKU}\ \isavar{Rv}{\isacharparenright}{\kern0pt}\ {\isacharparenleft}{\kern0pt}\isaconst{lvgKH}\ \isavar{Rv}{\isacharparenright}{\kern0pt}{\isacharparenright}{\kern0pt}\ {\isacharparenleft}{\kern0pt}\isaconst{sri{\isacharunderscore}{\kern0pt}tab{\isachardot}{\kern0pt}sgf{\isacharunderscore}{\kern0pt}gfix}\ {\isacharbraceleft}{\kern0pt}{\isadigit{1}}{\isadigit{0}}{\isacharcomma}{\kern0pt}\ {\isadigit{1}}{\isadigit{1}}{\isacharbraceright}{\kern0pt}\ \isaconst{lvnAr}{\isacharparenright}{\kern0pt}\ {\isacharparenleft}{\kern0pt}{\isasymlambda}{\isacharunderscore}{\kern0pt}\ {\isacharunderscore}{\kern0pt}{\isachardot}{\kern0pt}\ {\isacharbrackleft}{\kern0pt}{\isacharbrackright}{\kern0pt}{\isacharparenright}{\kern0pt}{\isacharparenright}{\kern0pt}\ \isavar{{\isasymDelta}}\ {\isacharparenleft}{\kern0pt}\isavar{Rv}\ \isactrlbold {\isasymcdot}\ \isavar{w}\ \isactrlbold {\isasymcdot}\ \isavar{u}{\isacharparenright}{\kern0pt}{\isacharsemicolon}{\kern0pt}\ \isaconst{prf{\isacharunderscore}{\kern0pt}derives{\isachardot}{\kern0pt}entails}\ {\isacharparenleft}{\kern0pt}\isaconst{sri{\isacharunderscore}{\kern0pt}host{\isachardot}{\kern0pt}sri{\isacharunderscore}{\kern0pt}derives}\ {\isacharbraceleft}{\kern0pt}{\isadigit{1}}{\isadigit{0}}{\isacharcomma}{\kern0pt}\ {\isadigit{1}}{\isadigit{1}}{\isacharbraceright}{\kern0pt}\ \isaconst{lvnAr}\ {\isacharparenleft}{\kern0pt}\isaconst{lvgAnte}\ \isavar{Rv}\ {\isacharparenleft}{\kern0pt}\isaconst{lvgKU}\ \isavar{Rv}{\isacharparenright}{\kern0pt}\ {\isacharparenleft}{\kern0pt}\isaconst{lvgKH}\ \isavar{Rv}{\isacharparenright}{\kern0pt}{\isacharparenright}{\kern0pt}\ {\isacharparenleft}{\kern0pt}\isaconst{sri{\isacharunderscore}{\kern0pt}tab{\isachardot}{\kern0pt}sgf{\isacharunderscore}{\kern0pt}gfix}\ {\isacharbraceleft}{\kern0pt}{\isadigit{1}}{\isadigit{0}}{\isacharcomma}{\kern0pt}\ {\isadigit{1}}{\isadigit{1}}{\isacharbraceright}{\kern0pt}\ \isaconst{lvnAr}{\isacharparenright}{\kern0pt}\ {\isacharparenleft}{\kern0pt}{\isasymlambda}{\isacharunderscore}{\kern0pt}\ {\isacharunderscore}{\kern0pt}{\isachardot}{\kern0pt}\ {\isacharbrackleft}{\kern0pt}{\isacharbrackright}{\kern0pt}{\isacharparenright}{\kern0pt}{\isacharparenright}{\kern0pt}\ \isavar{{\isasymDelta}}\ {\isacharparenleft}{\kern0pt}\isaconst{c{\isadigit{3}}xF}\ {\isadigit{1}}{\isadigit{0}}\ {\isacharbrackleft}{\kern0pt}\isavar{w}{\isacharcomma}{\kern0pt}\ \isavar{x}{\isacharbrackright}{\kern0pt}\ {\isacharparenleft}{\kern0pt}\isavar{Q}\ \isactrlbold {\isasymcdot}\ \isavar{y}{\isacharparenright}{\kern0pt}{\isacharparenright}{\kern0pt}{\isacharsemicolon}{\kern0pt}\ {\isasymAnd}\isabound{{\isasymTheta}}{\isachardot}{\kern0pt}\ {\isasymlbrakk}\isaconst{wfcW}\ {\isacharparenleft}{\kern0pt}\isaconst{wftx}\ {\isacharbraceleft}{\kern0pt}{\isadigit{1}}{\isadigit{0}}{\isacharcomma}{\kern0pt}\ {\isadigit{1}}{\isadigit{1}}{\isacharbraceright}{\kern0pt}{\isacharparenright}{\kern0pt}\ \isabound{{\isasymTheta}}{\isacharsemicolon}{\kern0pt}\ {\isasymAnd}\isabound{{\isasymphi}}{\isachardot}{\kern0pt}\ \isaconst{prf{\isacharunderscore}{\kern0pt}derives{\isachardot}{\kern0pt}entails}\ {\isacharparenleft}{\kern0pt}\isaconst{sri{\isacharunderscore}{\kern0pt}host{\isachardot}{\kern0pt}sri{\isacharunderscore}{\kern0pt}derives}\ {\isacharbraceleft}{\kern0pt}{\isadigit{1}}{\isadigit{0}}{\isacharcomma}{\kern0pt}\ {\isadigit{1}}{\isadigit{1}}{\isacharbraceright}{\kern0pt}\ \isaconst{lvnAr}\ {\isacharparenleft}{\kern0pt}\isaconst{lvgAnte}\ \isavar{Rv}\ {\isacharparenleft}{\kern0pt}\isaconst{lvgKU}\ \isavar{Rv}{\isacharparenright}{\kern0pt}\ {\isacharparenleft}{\kern0pt}\isaconst{lvgKH}\ \isavar{Rv}{\isacharparenright}{\kern0pt}{\isacharparenright}{\kern0pt}\ {\isacharparenleft}{\kern0pt}\isaconst{sri{\isacharunderscore}{\kern0pt}tab{\isachardot}{\kern0pt}sgf{\isacharunderscore}{\kern0pt}gfix}\ {\isacharbraceleft}{\kern0pt}{\isadigit{1}}{\isadigit{0}}{\isacharcomma}{\kern0pt}\ {\isadigit{1}}{\isadigit{1}}{\isacharbraceright}{\kern0pt}\ \isaconst{lvnAr}{\isacharparenright}{\kern0pt}\ {\isacharparenleft}{\kern0pt}{\isasymlambda}{\isacharunderscore}{\kern0pt}\ {\isacharunderscore}{\kern0pt}{\isachardot}{\kern0pt}\ {\isacharbrackleft}{\kern0pt}{\isacharbrackright}{\kern0pt}{\isacharparenright}{\kern0pt}{\isacharparenright}{\kern0pt}\ \isavar{{\isasymDelta}}\ \isabound{{\isasymphi}}\ {\isasymLongrightarrow}\ \isaconst{prf{\isacharunderscore}{\kern0pt}derives{\isachardot}{\kern0pt}entails}\ {\isacharparenleft}{\kern0pt}\isaconst{sri{\isacharunderscore}{\kern0pt}host{\isachardot}{\kern0pt}sri{\isacharunderscore}{\kern0pt}derives}\ {\isacharbraceleft}{\kern0pt}{\isadigit{1}}{\isadigit{0}}{\isacharcomma}{\kern0pt}\ {\isadigit{1}}{\isadigit{1}}{\isacharbraceright}{\kern0pt}\ \isaconst{lvnAr}\ {\isacharparenleft}{\kern0pt}\isaconst{lvgAnte}\ \isavar{Rv}\ {\isacharparenleft}{\kern0pt}\isaconst{lvgKU}\ \isavar{Rv}{\isacharparenright}{\kern0pt}\ {\isacharparenleft}{\kern0pt}\isaconst{lvgKH}\ \isavar{Rv}{\isacharparenright}{\kern0pt}{\isacharparenright}{\kern0pt}\ {\isacharparenleft}{\kern0pt}\isaconst{sri{\isacharunderscore}{\kern0pt}tab{\isachardot}{\kern0pt}sgf{\isacharunderscore}{\kern0pt}gfix}\ {\isacharbraceleft}{\kern0pt}{\isadigit{1}}{\isadigit{0}}{\isacharcomma}{\kern0pt}\ {\isadigit{1}}{\isadigit{1}}{\isacharbraceright}{\kern0pt}\ \isaconst{lvnAr}{\isacharparenright}{\kern0pt}\ {\isacharparenleft}{\kern0pt}{\isasymlambda}{\isacharunderscore}{\kern0pt}\ {\isacharunderscore}{\kern0pt}{\isachardot}{\kern0pt}\ {\isacharbrackleft}{\kern0pt}{\isacharbrackright}{\kern0pt}{\isacharparenright}{\kern0pt}{\isacharparenright}{\kern0pt}\ \isabound{{\isasymTheta}}\ \isabound{{\isasymphi}}{\isacharsemicolon}{\kern0pt}\ \isaconst{prf{\isacharunderscore}{\kern0pt}derives{\isachardot}{\kern0pt}entails}\ {\isacharparenleft}{\kern0pt}\isaconst{sri{\isacharunderscore}{\kern0pt}host{\isachardot}{\kern0pt}sri{\isacharunderscore}{\kern0pt}derives}\ {\isacharbraceleft}{\kern0pt}{\isadigit{1}}{\isadigit{0}}{\isacharcomma}{\kern0pt}\ {\isadigit{1}}{\isadigit{1}}{\isacharbraceright}{\kern0pt}\ \isaconst{lvnAr}\ {\isacharparenleft}{\kern0pt}\isaconst{lvgAnte}\ \isavar{Rv}\ {\isacharparenleft}{\kern0pt}\isaconst{lvgKU}\ \isavar{Rv}{\isacharparenright}{\kern0pt}\ {\isacharparenleft}{\kern0pt}\isaconst{lvgKH}\ \isavar{Rv}{\isacharparenright}{\kern0pt}{\isacharparenright}{\kern0pt}\ {\isacharparenleft}{\kern0pt}\isaconst{sri{\isacharunderscore}{\kern0pt}tab{\isachardot}{\kern0pt}sgf{\isacharunderscore}{\kern0pt}gfix}\ {\isacharbraceleft}{\kern0pt}{\isadigit{1}}{\isadigit{0}}{\isacharcomma}{\kern0pt}\ {\isadigit{1}}{\isadigit{1}}{\isacharbraceright}{\kern0pt}\ \isaconst{lvnAr}{\isacharparenright}{\kern0pt}\ {\isacharparenleft}{\kern0pt}{\isasymlambda}{\isacharunderscore}{\kern0pt}\ {\isacharunderscore}{\kern0pt}{\isachardot}{\kern0pt}\ {\isacharbrackleft}{\kern0pt}{\isacharbrackright}{\kern0pt}{\isacharparenright}{\kern0pt}{\isacharparenright}{\kern0pt}\ \isabound{{\isasymTheta}}\ {\isacharparenleft}{\kern0pt}\isavar{Q}\ \isactrlbold {\isasymcdot}\ \isavar{y}{\isacharparenright}{\kern0pt}{\isasymrbrakk}\ {\isasymLongrightarrow}\ \isaconst{prf{\isacharunderscore}{\kern0pt}derives{\isachardot}{\kern0pt}entails}\ {\isacharparenleft}{\kern0pt}\isaconst{sri{\isacharunderscore}{\kern0pt}host{\isachardot}{\kern0pt}sri{\isacharunderscore}{\kern0pt}derives}\ {\isacharbraceleft}{\kern0pt}{\isadigit{1}}{\isadigit{0}}{\isacharcomma}{\kern0pt}\ {\isadigit{1}}{\isadigit{1}}{\isacharbraceright}{\kern0pt}\ \isaconst{lvnAr}\ {\isacharparenleft}{\kern0pt}\isaconst{lvgAnte}\ \isavar{Rv}\ {\isacharparenleft}{\kern0pt}\isaconst{lvgKU}\ \isavar{Rv}{\isacharparenright}{\kern0pt}\ {\isacharparenleft}{\kern0pt}\isaconst{lvgKH}\ \isavar{Rv}{\isacharparenright}{\kern0pt}{\isacharparenright}{\kern0pt}\ {\isacharparenleft}{\kern0pt}\isaconst{sri{\isacharunderscore}{\kern0pt}tab{\isachardot}{\kern0pt}sgf{\isacharunderscore}{\kern0pt}gfix}\ {\isacharbraceleft}{\kern0pt}{\isadigit{1}}{\isadigit{0}}{\isacharcomma}{\kern0pt}\ {\isadigit{1}}{\isadigit{1}}{\isacharbraceright}{\kern0pt}\ \isaconst{lvnAr}{\isacharparenright}{\kern0pt}\ {\isacharparenleft}{\kern0pt}{\isasymlambda}{\isacharunderscore}{\kern0pt}\ {\isacharunderscore}{\kern0pt}{\isachardot}{\kern0pt}\ {\isacharbrackleft}{\kern0pt}{\isacharbrackright}{\kern0pt}{\isacharparenright}{\kern0pt}{\isacharparenright}{\kern0pt}\ \isabound{{\isasymTheta}}\ {\isacharparenleft}{\kern0pt}\isaconst{lvgTO}\ \isavar{Rv}\ {\isacharparenleft}{\kern0pt}\isaconst{lvgKU}\ \isavar{Rv}{\isacharparenright}{\kern0pt}\ {\isacharparenleft}{\kern0pt}\isaconst{lvgKH}\ \isavar{Rv}{\isacharparenright}{\kern0pt}\ \isavar{u}\ \isactrlbold {\isasymcdot}\ \isaconst{trP}\ \isactrlbold {\isadigit{0}}\ {\isacharparenleft}{\kern0pt}\isaconst{mkAppS}\ \isavar{C}\ {\isacharparenleft}{\kern0pt}\isaconst{trNumC}\ \isavar{y}{\isacharparenright}{\kern0pt}{\isacharparenright}{\kern0pt}\ {\isacharparenleft}{\kern0pt}\isactrlbold n\isaconst{Suc}\ {\isadigit{0}}{\isacharparenright}{\kern0pt}{\isacharparenright}{\kern0pt}{\isacharsemicolon}{\kern0pt}\ {\isasymAnd}\isabound{{\isasymTheta}}\ \isabound{v}{\isachardot}{\kern0pt}\ {\isasymlbrakk}\isaconst{wfcW}\ {\isacharparenleft}{\kern0pt}\isaconst{wftx}\ {\isacharbraceleft}{\kern0pt}{\isadigit{1}}{\isadigit{0}}{\isacharcomma}{\kern0pt}\ {\isadigit{1}}{\isadigit{1}}{\isacharbraceright}{\kern0pt}{\isacharparenright}{\kern0pt}\ \isabound{{\isasymTheta}}{\isacharsemicolon}{\kern0pt}\ {\isasymAnd}\isabound{{\isasymphi}}{\isachardot}{\kern0pt}\ \isaconst{prf{\isacharunderscore}{\kern0pt}derives{\isachardot}{\kern0pt}entails}\ {\isacharparenleft}{\kern0pt}\isaconst{sri{\isacharunderscore}{\kern0pt}host{\isachardot}{\kern0pt}sri{\isacharunderscore}{\kern0pt}derives}\ {\isacharbraceleft}{\kern0pt}{\isadigit{1}}{\isadigit{0}}{\isacharcomma}{\kern0pt}\ {\isadigit{1}}{\isadigit{1}}{\isacharbraceright}{\kern0pt}\ \isaconst{lvnAr}\ {\isacharparenleft}{\kern0pt}\isaconst{lvgAnte}\ \isavar{Rv}\ {\isacharparenleft}{\kern0pt}\isaconst{lvgKU}\ \isavar{Rv}{\isacharparenright}{\kern0pt}\ {\isacharparenleft}{\kern0pt}\isaconst{lvgKH}\ \isavar{Rv}{\isacharparenright}{\kern0pt}{\isacharparenright}{\kern0pt}\ {\isacharparenleft}{\kern0pt}\isaconst{sri{\isacharunderscore}{\kern0pt}tab{\isachardot}{\kern0pt}sgf{\isacharunderscore}{\kern0pt}gfix}\ {\isacharbraceleft}{\kern0pt}{\isadigit{1}}{\isadigit{0}}{\isacharcomma}{\kern0pt}\ {\isadigit{1}}{\isadigit{1}}{\isacharbraceright}{\kern0pt}\ \isaconst{lvnAr}{\isacharparenright}{\kern0pt}\ {\isacharparenleft}{\kern0pt}{\isasymlambda}{\isacharunderscore}{\kern0pt}\ {\isacharunderscore}{\kern0pt}{\isachardot}{\kern0pt}\ {\isacharbrackleft}{\kern0pt}{\isacharbrackright}{\kern0pt}{\isacharparenright}{\kern0pt}{\isacharparenright}{\kern0pt}\ \isavar{{\isasymDelta}}\ \isabound{{\isasymphi}}\ {\isasymLongrightarrow}\ \isaconst{prf{\isacharunderscore}{\kern0pt}derives{\isachardot}{\kern0pt}entails}\ {\isacharparenleft}{\kern0pt}\isaconst{sri{\isacharunderscore}{\kern0pt}host{\isachardot}{\kern0pt}sri{\isacharunderscore}{\kern0pt}derives}\ {\isacharbraceleft}{\kern0pt}{\isadigit{1}}{\isadigit{0}}{\isacharcomma}{\kern0pt}\ {\isadigit{1}}{\isadigit{1}}{\isacharbraceright}{\kern0pt}\ \isaconst{lvnAr}\ {\isacharparenleft}{\kern0pt}\isaconst{lvgAnte}\ \isavar{Rv}\ {\isacharparenleft}{\kern0pt}\isaconst{lvgKU}\ \isavar{Rv}{\isacharparenright}{\kern0pt}\ {\isacharparenleft}{\kern0pt}\isaconst{lvgKH}\ \isavar{Rv}{\isacharparenright}{\kern0pt}{\isacharparenright}{\kern0pt}\ {\isacharparenleft}{\kern0pt}\isaconst{sri{\isacharunderscore}{\kern0pt}tab{\isachardot}{\kern0pt}sgf{\isacharunderscore}{\kern0pt}gfix}\ {\isacharbraceleft}{\kern0pt}{\isadigit{1}}{\isadigit{0}}{\isacharcomma}{\kern0pt}\ {\isadigit{1}}{\isadigit{1}}{\isacharbraceright}{\kern0pt}\ \isaconst{lvnAr}{\isacharparenright}{\kern0pt}\ {\isacharparenleft}{\kern0pt}{\isasymlambda}{\isacharunderscore}{\kern0pt}\ {\isacharunderscore}{\kern0pt}{\isachardot}{\kern0pt}\ {\isacharbrackleft}{\kern0pt}{\isacharbrackright}{\kern0pt}{\isacharparenright}{\kern0pt}{\isacharparenright}{\kern0pt}\ \isabound{{\isasymTheta}}\ \isabound{{\isasymphi}}{\isacharsemicolon}{\kern0pt}\ \isaconst{wft}\ \isabound{v}{\isacharsemicolon}{\kern0pt}\ \isaconst{prf{\isacharunderscore}{\kern0pt}derives{\isachardot}{\kern0pt}entails}\ {\isacharparenleft}{\kern0pt}\isaconst{sri{\isacharunderscore}{\kern0pt}host{\isachardot}{\kern0pt}sri{\isacharunderscore}{\kern0pt}derives}\ {\isacharbraceleft}{\kern0pt}{\isadigit{1}}{\isadigit{0}}{\isacharcomma}{\kern0pt}\ {\isadigit{1}}{\isadigit{1}}{\isacharbraceright}{\kern0pt}\ \isaconst{lvnAr}\ {\isacharparenleft}{\kern0pt}\isaconst{lvgAnte}\ \isavar{Rv}\ {\isacharparenleft}{\kern0pt}\isaconst{lvgKU}\ \isavar{Rv}{\isacharparenright}{\kern0pt}\ {\isacharparenleft}{\kern0pt}\isaconst{lvgKH}\ \isavar{Rv}{\isacharparenright}{\kern0pt}{\isacharparenright}{\kern0pt}\ {\isacharparenleft}{\kern0pt}\isaconst{sri{\isacharunderscore}{\kern0pt}tab{\isachardot}{\kern0pt}sgf{\isacharunderscore}{\kern0pt}gfix}\ {\isacharbraceleft}{\kern0pt}{\isadigit{1}}{\isadigit{0}}{\isacharcomma}{\kern0pt}\ {\isadigit{1}}{\isadigit{1}}{\isacharbraceright}{\kern0pt}\ \isaconst{lvnAr}{\isacharparenright}{\kern0pt}\ {\isacharparenleft}{\kern0pt}{\isasymlambda}{\isacharunderscore}{\kern0pt}\ {\isacharunderscore}{\kern0pt}{\isachardot}{\kern0pt}\ {\isacharbrackleft}{\kern0pt}{\isacharbrackright}{\kern0pt}{\isacharparenright}{\kern0pt}{\isacharparenright}{\kern0pt}\ \isabound{{\isasymTheta}}\ {\isacharparenleft}{\kern0pt}\isabound{v}\ \isactrlbold N{\isacharparenright}{\kern0pt}{\isacharsemicolon}{\kern0pt}\ \isaconst{prf{\isacharunderscore}{\kern0pt}derives{\isachardot}{\kern0pt}entails}\ {\isacharparenleft}{\kern0pt}\isaconst{sri{\isacharunderscore}{\kern0pt}host{\isachardot}{\kern0pt}sri{\isacharunderscore}{\kern0pt}derives}\ {\isacharbraceleft}{\kern0pt}{\isadigit{1}}{\isadigit{0}}{\isacharcomma}{\kern0pt}\ {\isadigit{1}}{\isadigit{1}}{\isacharbraceright}{\kern0pt}\ \isaconst{lvnAr}\ {\isacharparenleft}{\kern0pt}\isaconst{lvgAnte}\ \isavar{Rv}\ {\isacharparenleft}{\kern0pt}\isaconst{lvgKU}\ \isavar{Rv}{\isacharparenright}{\kern0pt}\ {\isacharparenleft}{\kern0pt}\isaconst{lvgKH}\ \isavar{Rv}{\isacharparenright}{\kern0pt}{\isacharparenright}{\kern0pt}\ {\isacharparenleft}{\kern0pt}\isaconst{sri{\isacharunderscore}{\kern0pt}tab{\isachardot}{\kern0pt}sgf{\isacharunderscore}{\kern0pt}gfix}\ {\isacharbraceleft}{\kern0pt}{\isadigit{1}}{\isadigit{0}}{\isacharcomma}{\kern0pt}\ {\isadigit{1}}{\isadigit{1}}{\isacharbraceright}{\kern0pt}\ \isaconst{lvnAr}{\isacharparenright}{\kern0pt}\ {\isacharparenleft}{\kern0pt}{\isasymlambda}{\isacharunderscore}{\kern0pt}\ {\isacharunderscore}{\kern0pt}{\isachardot}{\kern0pt}\ {\isacharbrackleft}{\kern0pt}{\isacharbrackright}{\kern0pt}{\isacharparenright}{\kern0pt}{\isacharparenright}{\kern0pt}\ \isabound{{\isasymTheta}}\ {\isacharparenleft}{\kern0pt}\isavar{Rv}\ \isactrlbold {\isasymcdot}\ \isabound{v}\ \isactrlbold {\isasymcdot}\ \isavar{u}{\isacharparenright}{\kern0pt}{\isasymrbrakk}\ {\isasymLongrightarrow}\ \isaconst{prf{\isacharunderscore}{\kern0pt}derives{\isachardot}{\kern0pt}entails}\ {\isacharparenleft}{\kern0pt}\isaconst{sri{\isacharunderscore}{\kern0pt}host{\isachardot}{\kern0pt}sri{\isacharunderscore}{\kern0pt}derives}\ {\isacharbraceleft}{\kern0pt}{\isadigit{1}}{\isadigit{0}}{\isacharcomma}{\kern0pt}\ {\isadigit{1}}{\isadigit{1}}{\isacharbraceright}{\kern0pt}\ \isaconst{lvnAr}\ {\isacharparenleft}{\kern0pt}\isaconst{lvgAnte}\ \isavar{Rv}\ {\isacharparenleft}{\kern0pt}\isaconst{lvgKU}\ \isavar{Rv}{\isacharparenright}{\kern0pt}\ {\isacharparenleft}{\kern0pt}\isaconst{lvgKH}\ \isavar{Rv}{\isacharparenright}{\kern0pt}{\isacharparenright}{\kern0pt}\ {\isacharparenleft}{\kern0pt}\isaconst{sri{\isacharunderscore}{\kern0pt}tab{\isachardot}{\kern0pt}sgf{\isacharunderscore}{\kern0pt}gfix}\ {\isacharbraceleft}{\kern0pt}{\isadigit{1}}{\isadigit{0}}{\isacharcomma}{\kern0pt}\ {\isadigit{1}}{\isadigit{1}}{\isacharbraceright}{\kern0pt}\ \isaconst{lvnAr}{\isacharparenright}{\kern0pt}\ {\isacharparenleft}{\kern0pt}{\isasymlambda}{\isacharunderscore}{\kern0pt}\ {\isacharunderscore}{\kern0pt}{\isachardot}{\kern0pt}\ {\isacharbrackleft}{\kern0pt}{\isacharbrackright}{\kern0pt}{\isacharparenright}{\kern0pt}{\isacharparenright}{\kern0pt}\ \isabound{{\isasymTheta}}\ {\isacharparenleft}{\kern0pt}\isaconst{bsub}\ \isabound{v}\ {\isacharparenleft}{\kern0pt}\isaconst{lvw{\isacharunderscore}{\kern0pt}Mg}\ \isavar{Rv}{\isacharparenright}{\kern0pt}{\isacharparenright}{\kern0pt}{\isasymrbrakk}\ {\isasymLongrightarrow}\ \isaconst{prf{\isacharunderscore}{\kern0pt}derives{\isachardot}{\kern0pt}entails}\ {\isacharparenleft}{\kern0pt}\isaconst{sri{\isacharunderscore}{\kern0pt}host{\isachardot}{\kern0pt}sri{\isacharunderscore}{\kern0pt}derives}\ {\isacharbraceleft}{\kern0pt}{\isadigit{1}}{\isadigit{0}}{\isacharcomma}{\kern0pt}\ {\isadigit{1}}{\isadigit{1}}{\isacharbraceright}{\kern0pt}\ \isaconst{lvnAr}\ {\isacharparenleft}{\kern0pt}\isaconst{lvgAnte}\ \isavar{Rv}\ {\isacharparenleft}{\kern0pt}\isaconst{lvgKU}\ \isavar{Rv}{\isacharparenright}{\kern0pt}\ {\isacharparenleft}{\kern0pt}\isaconst{lvgKH}\ \isavar{Rv}{\isacharparenright}{\kern0pt}{\isacharparenright}{\kern0pt}\ {\isacharparenleft}{\kern0pt}\isaconst{sri{\isacharunderscore}{\kern0pt}tab{\isachardot}{\kern0pt}sgf{\isacharunderscore}{\kern0pt}gfix}\ {\isacharbraceleft}{\kern0pt}{\isadigit{1}}{\isadigit{0}}{\isacharcomma}{\kern0pt}\ {\isadigit{1}}{\isadigit{1}}{\isacharbraceright}{\kern0pt}\ \isaconst{lvnAr}{\isacharparenright}{\kern0pt}\ {\isacharparenleft}{\kern0pt}{\isasymlambda}{\isacharunderscore}{\kern0pt}\ {\isacharunderscore}{\kern0pt}{\isachardot}{\kern0pt}\ {\isacharbrackleft}{\kern0pt}{\isacharbrackright}{\kern0pt}{\isacharparenright}{\kern0pt}{\isacharparenright}{\kern0pt}\ \isavar{{\isasymDelta}}\ {\isacharparenleft}{\kern0pt}\isaconst{lvgTO}\ \isavar{Rv}\ {\isacharparenleft}{\kern0pt}\isaconst{lvgKU}\ \isavar{Rv}{\isacharparenright}{\kern0pt}\ {\isacharparenleft}{\kern0pt}\isaconst{lvgKH}\ \isavar{Rv}{\isacharparenright}{\kern0pt}\ \isavar{u}\ \isactrlbold {\isasymcdot}\ \isaconst{trP}\ \isactrlbold {\isadigit{0}}\ {\isacharparenleft}{\kern0pt}\isaconst{lvpRcO}\ \isavar{C}\ \isavar{w}\ \isavar{x}\ \isavar{y}{\isacharparenright}{\kern0pt}\ {\isacharparenleft}{\kern0pt}\isactrlbold n\isaconst{Suc}\ {\isadigit{0}}{\isacharparenright}{\kern0pt}{\isacharparenright}{\kern0pt}}%
}%
\SNIP{SIGA-Paper-Statements:context:lvg+10-0}{%
\isakeywordONE{context}\isamarkupfalse%
\ lvg%
}%
\SNIP{SIGA-Paper-Statements:thm:tcm-lvwMg+1-0}{%
\isakeywordONE{thm}\isamarkupfalse%
\ tcm{\isacharunderscore}{\kern0pt}lvwMg%
\isanewline%
}%
\SNIP{SIGA-Paper-Statements:thm:tcm-lvwMg+1-1}{%
\isa{{\isasymlbrakk}\isaconst{lvg}\ \isavar{Rv}\ \isavar{Ltv}\ \isavar{Dv}{\isacharsemicolon}{\kern0pt}\ \isaconst{wfcW}\ {\isacharparenleft}{\kern0pt}\isaconst{wftx}\ {\isacharbraceleft}{\kern0pt}{\isadigit{1}}{\isadigit{0}}{\isacharcomma}{\kern0pt}\ {\isadigit{1}}{\isadigit{1}}{\isacharbraceright}{\kern0pt}{\isacharparenright}{\kern0pt}\ \isavar{{\isasymTheta}}{\isacharsemicolon}{\kern0pt}\ \isaconst{prf{\isacharunderscore}{\kern0pt}derives{\isachardot}{\kern0pt}entails}\ {\isacharparenleft}{\kern0pt}\isaconst{sri{\isacharunderscore}{\kern0pt}host{\isachardot}{\kern0pt}sri{\isacharunderscore}{\kern0pt}derives}\ {\isacharbraceleft}{\kern0pt}{\isadigit{1}}{\isadigit{0}}{\isacharcomma}{\kern0pt}\ {\isadigit{1}}{\isadigit{1}}{\isacharbraceright}{\kern0pt}\ \isaconst{lvnAr}\ {\isacharparenleft}{\kern0pt}\isaconst{lvgAnte}\ \isavar{Rv}\ {\isacharparenleft}{\kern0pt}\isaconst{lvgKU}\ \isavar{Rv}{\isacharparenright}{\kern0pt}\ {\isacharparenleft}{\kern0pt}\isaconst{lvgKH}\ \isavar{Rv}{\isacharparenright}{\kern0pt}{\isacharparenright}{\kern0pt}\ {\isacharparenleft}{\kern0pt}\isaconst{sri{\isacharunderscore}{\kern0pt}tab{\isachardot}{\kern0pt}sgf{\isacharunderscore}{\kern0pt}gfix}\ {\isacharbraceleft}{\kern0pt}{\isadigit{1}}{\isadigit{0}}{\isacharcomma}{\kern0pt}\ {\isadigit{1}}{\isadigit{1}}{\isacharbraceright}{\kern0pt}\ \isaconst{lvnAr}{\isacharparenright}{\kern0pt}\ {\isacharparenleft}{\kern0pt}{\isasymlambda}{\isacharunderscore}{\kern0pt}\ {\isacharunderscore}{\kern0pt}{\isachardot}{\kern0pt}\ {\isacharbrackleft}{\kern0pt}{\isacharbrackright}{\kern0pt}{\isacharparenright}{\kern0pt}{\isacharparenright}{\kern0pt}\ \isavar{{\isasymTheta}}\ {\isacharparenleft}{\kern0pt}\isavar{v}\ \isactrlbold N{\isacharparenright}{\kern0pt}{\isasymrbrakk}\ {\isasymLongrightarrow}\ \isaconst{prf{\isacharunderscore}{\kern0pt}derives{\isachardot}{\kern0pt}entails}\ {\isacharparenleft}{\kern0pt}\isaconst{sri{\isacharunderscore}{\kern0pt}host{\isachardot}{\kern0pt}sri{\isacharunderscore}{\kern0pt}derives}\ {\isacharbraceleft}{\kern0pt}{\isadigit{1}}{\isadigit{0}}{\isacharcomma}{\kern0pt}\ {\isadigit{1}}{\isadigit{1}}{\isacharbraceright}{\kern0pt}\ \isaconst{lvnAr}\ {\isacharparenleft}{\kern0pt}\isaconst{lvgAnte}\ \isavar{Rv}\ {\isacharparenleft}{\kern0pt}\isaconst{lvgKU}\ \isavar{Rv}{\isacharparenright}{\kern0pt}\ {\isacharparenleft}{\kern0pt}\isaconst{lvgKH}\ \isavar{Rv}{\isacharparenright}{\kern0pt}{\isacharparenright}{\kern0pt}\ {\isacharparenleft}{\kern0pt}\isaconst{sri{\isacharunderscore}{\kern0pt}tab{\isachardot}{\kern0pt}sgf{\isacharunderscore}{\kern0pt}gfix}\ {\isacharbraceleft}{\kern0pt}{\isadigit{1}}{\isadigit{0}}{\isacharcomma}{\kern0pt}\ {\isadigit{1}}{\isadigit{1}}{\isacharbraceright}{\kern0pt}\ \isaconst{lvnAr}{\isacharparenright}{\kern0pt}\ {\isacharparenleft}{\kern0pt}{\isasymlambda}{\isacharunderscore}{\kern0pt}\ {\isacharunderscore}{\kern0pt}{\isachardot}{\kern0pt}\ {\isacharbrackleft}{\kern0pt}{\isacharbrackright}{\kern0pt}{\isacharparenright}{\kern0pt}{\isacharparenright}{\kern0pt}\ \isavar{{\isasymTheta}}\ {\isacharparenleft}{\kern0pt}\isaconst{bsub}\ \isavar{v}\ {\isacharparenleft}{\kern0pt}\isaconst{lvw{\isacharunderscore}{\kern0pt}Mg}\ \isavar{Rv}{\isacharparenright}{\kern0pt}{\isacharparenright}{\kern0pt}}%
}%
\SNIP{SIGA-Paper-Statements:thm:lvw-Sing+1-0}{%
\isakeywordONE{thm}\isamarkupfalse%
\ lvw{\isacharunderscore}{\kern0pt}Sing%
\isanewline%
}%
\SNIP{SIGA-Paper-Statements:thm:lvw-Sing+1-1}{%
\isa{{\isasymlbrakk}\isaconst{lvg}\ \isavar{Rv}\ \isavar{Ltv}\ \isavar{Dv}{\isacharsemicolon}{\kern0pt}\ \isaconst{wfcW}\ {\isacharparenleft}{\kern0pt}\isaconst{wftx}\ {\isacharbraceleft}{\kern0pt}{\isadigit{1}}{\isadigit{0}}{\isacharcomma}{\kern0pt}\ {\isadigit{1}}{\isadigit{1}}{\isacharbraceright}{\kern0pt}{\isacharparenright}{\kern0pt}\ \isavar{{\isasymGamma}}{\isasymrbrakk}\ {\isasymLongrightarrow}\ \isaconst{prf{\isacharunderscore}{\kern0pt}derives{\isachardot}{\kern0pt}entails}\ {\isacharparenleft}{\kern0pt}\isaconst{sri{\isacharunderscore}{\kern0pt}host{\isachardot}{\kern0pt}sri{\isacharunderscore}{\kern0pt}derives}\ {\isacharbraceleft}{\kern0pt}{\isadigit{1}}{\isadigit{0}}{\isacharcomma}{\kern0pt}\ {\isadigit{1}}{\isadigit{1}}{\isacharbraceright}{\kern0pt}\ \isaconst{lvnAr}\ {\isacharparenleft}{\kern0pt}\isaconst{lvgAnte}\ \isavar{Rv}\ {\isacharparenleft}{\kern0pt}\isaconst{lvgKU}\ \isavar{Rv}{\isacharparenright}{\kern0pt}\ {\isacharparenleft}{\kern0pt}\isaconst{lvgKH}\ \isavar{Rv}{\isacharparenright}{\kern0pt}{\isacharparenright}{\kern0pt}\ {\isacharparenleft}{\kern0pt}\isaconst{sri{\isacharunderscore}{\kern0pt}tab{\isachardot}{\kern0pt}sgf{\isacharunderscore}{\kern0pt}gfix}\ {\isacharbraceleft}{\kern0pt}{\isadigit{1}}{\isadigit{0}}{\isacharcomma}{\kern0pt}\ {\isadigit{1}}{\isadigit{1}}{\isacharbraceright}{\kern0pt}\ \isaconst{lvnAr}{\isacharparenright}{\kern0pt}\ {\isacharparenleft}{\kern0pt}{\isasymlambda}{\isacharunderscore}{\kern0pt}\ {\isacharunderscore}{\kern0pt}{\isachardot}{\kern0pt}\ {\isacharbrackleft}{\kern0pt}{\isacharbrackright}{\kern0pt}{\isacharparenright}{\kern0pt}{\isacharparenright}{\kern0pt}\ \isavar{{\isasymGamma}}\ {\isacharparenleft}{\kern0pt}\isaconst{lvw{\isacharunderscore}{\kern0pt}SinSg}\ \isavar{Rv}{\isacharparenright}{\kern0pt}}%
}%
\SNIP{SIGA-Paper-Statements:thm:lvw-Soutg+1-0}{%
\isakeywordONE{thm}\isamarkupfalse%
\ lvw{\isacharunderscore}{\kern0pt}Soutg%
\isanewline%
}%
\SNIP{SIGA-Paper-Statements:thm:lvw-Soutg+1-1}{%
\isa{{\isasymlbrakk}\isaconst{lvg}\ \isavar{Rv}\ \isavar{Ltv}\ \isavar{Dv}{\isacharsemicolon}{\kern0pt}\ \isaconst{wfcW}\ {\isacharparenleft}{\kern0pt}\isaconst{wftx}\ {\isacharbraceleft}{\kern0pt}{\isadigit{1}}{\isadigit{0}}{\isacharcomma}{\kern0pt}\ {\isadigit{1}}{\isadigit{1}}{\isacharbraceright}{\kern0pt}{\isacharparenright}{\kern0pt}\ \isavar{{\isasymGamma}}{\isasymrbrakk}\ {\isasymLongrightarrow}\ \isaconst{prf{\isacharunderscore}{\kern0pt}derives{\isachardot}{\kern0pt}entails}\ {\isacharparenleft}{\kern0pt}\isaconst{sri{\isacharunderscore}{\kern0pt}host{\isachardot}{\kern0pt}sri{\isacharunderscore}{\kern0pt}derives}\ {\isacharbraceleft}{\kern0pt}{\isadigit{1}}{\isadigit{0}}{\isacharcomma}{\kern0pt}\ {\isadigit{1}}{\isadigit{1}}{\isacharbraceright}{\kern0pt}\ \isaconst{lvnAr}\ {\isacharparenleft}{\kern0pt}\isaconst{lvgAnte}\ \isavar{Rv}\ {\isacharparenleft}{\kern0pt}\isaconst{lvgKU}\ \isavar{Rv}{\isacharparenright}{\kern0pt}\ {\isacharparenleft}{\kern0pt}\isaconst{lvgKH}\ \isavar{Rv}{\isacharparenright}{\kern0pt}{\isacharparenright}{\kern0pt}\ {\isacharparenleft}{\kern0pt}\isaconst{sri{\isacharunderscore}{\kern0pt}tab{\isachardot}{\kern0pt}sgf{\isacharunderscore}{\kern0pt}gfix}\ {\isacharbraceleft}{\kern0pt}{\isadigit{1}}{\isadigit{0}}{\isacharcomma}{\kern0pt}\ {\isadigit{1}}{\isadigit{1}}{\isacharbraceright}{\kern0pt}\ \isaconst{lvnAr}{\isacharparenright}{\kern0pt}\ {\isacharparenleft}{\kern0pt}{\isasymlambda}{\isacharunderscore}{\kern0pt}\ {\isacharunderscore}{\kern0pt}{\isachardot}{\kern0pt}\ {\isacharbrackleft}{\kern0pt}{\isacharbrackright}{\kern0pt}{\isacharparenright}{\kern0pt}{\isacharparenright}{\kern0pt}\ \isavar{{\isasymGamma}}\ {\isacharparenleft}{\kern0pt}\isaconst{lvw{\isacharunderscore}{\kern0pt}SoutSg}\ \isavar{Rv}{\isacharparenright}{\kern0pt}}%
}%
\SNIP{SIGA-Paper-Statements:thm:tc0-tout-setg+1-0}{%
\isakeywordONE{thm}\isamarkupfalse%
\ tc{\isadigit{0}}{\isacharunderscore}{\kern0pt}tout{\isacharunderscore}{\kern0pt}setg%
\isanewline%
}%
\SNIP{SIGA-Paper-Statements:thm:tc0-tout-setg+1-1}{%
\isa{{\isasymlbrakk}\isaconst{lvg}\ \isavar{Rv}\ \isavar{Ltv}\ \isavar{Dv}{\isacharsemicolon}{\kern0pt}\ \isaconst{wfcW}\ {\isacharparenleft}{\kern0pt}\isaconst{wftx}\ {\isacharbraceleft}{\kern0pt}{\isadigit{1}}{\isadigit{0}}{\isacharcomma}{\kern0pt}\ {\isadigit{1}}{\isadigit{1}}{\isacharbraceright}{\kern0pt}{\isacharparenright}{\kern0pt}\ \isavar{{\isasymDelta}}{\isacharsemicolon}{\kern0pt}\ \isaconst{wft}\ \isavar{u}{\isacharsemicolon}{\kern0pt}\ \isaconst{wft}\ \isavar{y}{\isacharsemicolon}{\kern0pt}\ \isaconst{prf{\isacharunderscore}{\kern0pt}derives{\isachardot}{\kern0pt}entails}\ {\isacharparenleft}{\kern0pt}\isaconst{sri{\isacharunderscore}{\kern0pt}host{\isachardot}{\kern0pt}sri{\isacharunderscore}{\kern0pt}derives}\ {\isacharbraceleft}{\kern0pt}{\isadigit{1}}{\isadigit{0}}{\isacharcomma}{\kern0pt}\ {\isadigit{1}}{\isadigit{1}}{\isacharbraceright}{\kern0pt}\ \isaconst{lvnAr}\ {\isacharparenleft}{\kern0pt}\isaconst{lvgAnte}\ \isavar{Rv}\ {\isacharparenleft}{\kern0pt}\isaconst{lvgKU}\ \isavar{Rv}{\isacharparenright}{\kern0pt}\ {\isacharparenleft}{\kern0pt}\isaconst{lvgKH}\ \isavar{Rv}{\isacharparenright}{\kern0pt}{\isacharparenright}{\kern0pt}\ {\isacharparenleft}{\kern0pt}\isaconst{sri{\isacharunderscore}{\kern0pt}tab{\isachardot}{\kern0pt}sgf{\isacharunderscore}{\kern0pt}gfix}\ {\isacharbraceleft}{\kern0pt}{\isadigit{1}}{\isadigit{0}}{\isacharcomma}{\kern0pt}\ {\isadigit{1}}{\isadigit{1}}{\isacharbraceright}{\kern0pt}\ \isaconst{lvnAr}{\isacharparenright}{\kern0pt}\ {\isacharparenleft}{\kern0pt}{\isasymlambda}{\isacharunderscore}{\kern0pt}\ {\isacharunderscore}{\kern0pt}{\isachardot}{\kern0pt}\ {\isacharbrackleft}{\kern0pt}{\isacharbrackright}{\kern0pt}{\isacharparenright}{\kern0pt}{\isacharparenright}{\kern0pt}\ \isavar{{\isasymDelta}}\ {\isacharparenleft}{\kern0pt}\isavar{y}\ \isactrlbold N{\isacharparenright}{\kern0pt}{\isacharsemicolon}{\kern0pt}\ \isaconst{prf{\isacharunderscore}{\kern0pt}derives{\isachardot}{\kern0pt}entails}\ {\isacharparenleft}{\kern0pt}\isaconst{sri{\isacharunderscore}{\kern0pt}host{\isachardot}{\kern0pt}sri{\isacharunderscore}{\kern0pt}derives}\ {\isacharbraceleft}{\kern0pt}{\isadigit{1}}{\isadigit{0}}{\isacharcomma}{\kern0pt}\ {\isadigit{1}}{\isadigit{1}}{\isacharbraceright}{\kern0pt}\ \isaconst{lvnAr}\ {\isacharparenleft}{\kern0pt}\isaconst{lvgAnte}\ \isavar{Rv}\ {\isacharparenleft}{\kern0pt}\isaconst{lvgKU}\ \isavar{Rv}{\isacharparenright}{\kern0pt}\ {\isacharparenleft}{\kern0pt}\isaconst{lvgKH}\ \isavar{Rv}{\isacharparenright}{\kern0pt}{\isacharparenright}{\kern0pt}\ {\isacharparenleft}{\kern0pt}\isaconst{sri{\isacharunderscore}{\kern0pt}tab{\isachardot}{\kern0pt}sgf{\isacharunderscore}{\kern0pt}gfix}\ {\isacharbraceleft}{\kern0pt}{\isadigit{1}}{\isadigit{0}}{\isacharcomma}{\kern0pt}\ {\isadigit{1}}{\isadigit{1}}{\isacharbraceright}{\kern0pt}\ \isaconst{lvnAr}{\isacharparenright}{\kern0pt}\ {\isacharparenleft}{\kern0pt}{\isasymlambda}{\isacharunderscore}{\kern0pt}\ {\isacharunderscore}{\kern0pt}{\isachardot}{\kern0pt}\ {\isacharbrackleft}{\kern0pt}{\isacharbrackright}{\kern0pt}{\isacharparenright}{\kern0pt}{\isacharparenright}{\kern0pt}\ \isavar{{\isasymDelta}}\ {\isacharparenleft}{\kern0pt}\isaconst{lvgTO}\ \isavar{Rv}\ {\isacharparenleft}{\kern0pt}\isaconst{lvgKU}\ \isavar{Rv}{\isacharparenright}{\kern0pt}\ {\isacharparenleft}{\kern0pt}\isaconst{lvgKH}\ \isavar{Rv}{\isacharparenright}{\kern0pt}\ \isavar{u}\ \isactrlbold {\isasymcdot}\ \isaconst{trP}\ \isactrlbold {\isadigit{0}}\ {\isacharparenleft}{\kern0pt}\isaconst{mkAppS}\ {\isacharparenleft}{\kern0pt}\isactrlbold n{\isasymlbrace}\isaconst{trmGfix}\ \isaconst{tc{\isadigit{0}}{\isacharunderscore}{\kern0pt}Phi{\isadigit{0}}}{\isasymrbrace}{\isacharparenright}{\kern0pt}\ {\isacharparenleft}{\kern0pt}\isaconst{trNumC}\ \isavar{y}{\isacharparenright}{\kern0pt}{\isacharparenright}{\kern0pt}\ {\isacharparenleft}{\kern0pt}\isactrlbold n\isaconst{Suc}\ {\isadigit{0}}{\isacharparenright}{\kern0pt}{\isacharparenright}{\kern0pt}{\isasymrbrakk}\ {\isasymLongrightarrow}\ \isaconst{prf{\isacharunderscore}{\kern0pt}derives{\isachardot}{\kern0pt}entails}\ {\isacharparenleft}{\kern0pt}\isaconst{sri{\isacharunderscore}{\kern0pt}host{\isachardot}{\kern0pt}sri{\isacharunderscore}{\kern0pt}derives}\ {\isacharbraceleft}{\kern0pt}{\isadigit{1}}{\isadigit{0}}{\isacharcomma}{\kern0pt}\ {\isadigit{1}}{\isadigit{1}}{\isacharbraceright}{\kern0pt}\ \isaconst{lvnAr}\ {\isacharparenleft}{\kern0pt}\isaconst{lvgAnte}\ \isavar{Rv}\ {\isacharparenleft}{\kern0pt}\isaconst{lvgKU}\ \isavar{Rv}{\isacharparenright}{\kern0pt}\ {\isacharparenleft}{\kern0pt}\isaconst{lvgKH}\ \isavar{Rv}{\isacharparenright}{\kern0pt}{\isacharparenright}{\kern0pt}\ {\isacharparenleft}{\kern0pt}\isaconst{sri{\isacharunderscore}{\kern0pt}tab{\isachardot}{\kern0pt}sgf{\isacharunderscore}{\kern0pt}gfix}\ {\isacharbraceleft}{\kern0pt}{\isadigit{1}}{\isadigit{0}}{\isacharcomma}{\kern0pt}\ {\isadigit{1}}{\isadigit{1}}{\isacharbraceright}{\kern0pt}\ \isaconst{lvnAr}{\isacharparenright}{\kern0pt}\ {\isacharparenleft}{\kern0pt}{\isasymlambda}{\isacharunderscore}{\kern0pt}\ {\isacharunderscore}{\kern0pt}{\isachardot}{\kern0pt}\ {\isacharbrackleft}{\kern0pt}{\isacharbrackright}{\kern0pt}{\isacharparenright}{\kern0pt}{\isacharparenright}{\kern0pt}\ \isavar{{\isasymDelta}}\ {\isacharparenleft}{\kern0pt}\isaconst{tc{\isadigit{0}}{\isacharunderscore}{\kern0pt}Set}\ \isavar{y}{\isacharparenright}{\kern0pt}}%
}%
\SNIP{SIGA-Paper-Statements:thm:tc0-V-mem-setg+1-0}{%
\isakeywordONE{thm}\isamarkupfalse%
\ tc{\isadigit{0}}{\isacharunderscore}{\kern0pt}V{\isacharunderscore}{\kern0pt}mem{\isacharunderscore}{\kern0pt}setg%
\isanewline%
}%
\SNIP{SIGA-Paper-Statements:thm:tc0-V-mem-setg+1-1}{%
\isa{{\isasymlbrakk}\isaconst{lvg}\ \isavar{Rv}\ \isavar{Ltv}\ \isavar{Dv}{\isacharsemicolon}{\kern0pt}\ \isaconst{wfcW}\ {\isacharparenleft}{\kern0pt}\isaconst{wftx}\ {\isacharbraceleft}{\kern0pt}{\isadigit{1}}{\isadigit{0}}{\isacharcomma}{\kern0pt}\ {\isadigit{1}}{\isadigit{1}}{\isacharbraceright}{\kern0pt}{\isacharparenright}{\kern0pt}\ \isavar{{\isasymDelta}}{\isacharsemicolon}{\kern0pt}\ \isaconst{wft}\ \isavar{u}{\isacharsemicolon}{\kern0pt}\ \isaconst{wft}\ \isavar{y}{\isacharsemicolon}{\kern0pt}\ \isaconst{prf{\isacharunderscore}{\kern0pt}derives{\isachardot}{\kern0pt}entails}\ {\isacharparenleft}{\kern0pt}\isaconst{sri{\isacharunderscore}{\kern0pt}host{\isachardot}{\kern0pt}sri{\isacharunderscore}{\kern0pt}derives}\ {\isacharbraceleft}{\kern0pt}{\isadigit{1}}{\isadigit{0}}{\isacharcomma}{\kern0pt}\ {\isadigit{1}}{\isadigit{1}}{\isacharbraceright}{\kern0pt}\ \isaconst{lvnAr}\ {\isacharparenleft}{\kern0pt}\isaconst{lvgAnte}\ \isavar{Rv}\ {\isacharparenleft}{\kern0pt}\isaconst{lvgKU}\ \isavar{Rv}{\isacharparenright}{\kern0pt}\ {\isacharparenleft}{\kern0pt}\isaconst{lvgKH}\ \isavar{Rv}{\isacharparenright}{\kern0pt}{\isacharparenright}{\kern0pt}\ {\isacharparenleft}{\kern0pt}\isaconst{sri{\isacharunderscore}{\kern0pt}tab{\isachardot}{\kern0pt}sgf{\isacharunderscore}{\kern0pt}gfix}\ {\isacharbraceleft}{\kern0pt}{\isadigit{1}}{\isadigit{0}}{\isacharcomma}{\kern0pt}\ {\isadigit{1}}{\isadigit{1}}{\isacharbraceright}{\kern0pt}\ \isaconst{lvnAr}{\isacharparenright}{\kern0pt}\ {\isacharparenleft}{\kern0pt}{\isasymlambda}{\isacharunderscore}{\kern0pt}\ {\isacharunderscore}{\kern0pt}{\isachardot}{\kern0pt}\ {\isacharbrackleft}{\kern0pt}{\isacharbrackright}{\kern0pt}{\isacharparenright}{\kern0pt}{\isacharparenright}{\kern0pt}\ \isavar{{\isasymDelta}}\ {\isacharparenleft}{\kern0pt}\isavar{y}\ \isactrlbold N{\isacharparenright}{\kern0pt}{\isacharsemicolon}{\kern0pt}\ \isaconst{prf{\isacharunderscore}{\kern0pt}derives{\isachardot}{\kern0pt}entails}\ {\isacharparenleft}{\kern0pt}\isaconst{sri{\isacharunderscore}{\kern0pt}host{\isachardot}{\kern0pt}sri{\isacharunderscore}{\kern0pt}derives}\ {\isacharbraceleft}{\kern0pt}{\isadigit{1}}{\isadigit{0}}{\isacharcomma}{\kern0pt}\ {\isadigit{1}}{\isadigit{1}}{\isacharbraceright}{\kern0pt}\ \isaconst{lvnAr}\ {\isacharparenleft}{\kern0pt}\isaconst{lvgAnte}\ \isavar{Rv}\ {\isacharparenleft}{\kern0pt}\isaconst{lvgKU}\ \isavar{Rv}{\isacharparenright}{\kern0pt}\ {\isacharparenleft}{\kern0pt}\isaconst{lvgKH}\ \isavar{Rv}{\isacharparenright}{\kern0pt}{\isacharparenright}{\kern0pt}\ {\isacharparenleft}{\kern0pt}\isaconst{sri{\isacharunderscore}{\kern0pt}tab{\isachardot}{\kern0pt}sgf{\isacharunderscore}{\kern0pt}gfix}\ {\isacharbraceleft}{\kern0pt}{\isadigit{1}}{\isadigit{0}}{\isacharcomma}{\kern0pt}\ {\isadigit{1}}{\isadigit{1}}{\isacharbraceright}{\kern0pt}\ \isaconst{lvnAr}{\isacharparenright}{\kern0pt}\ {\isacharparenleft}{\kern0pt}{\isasymlambda}{\isacharunderscore}{\kern0pt}\ {\isacharunderscore}{\kern0pt}{\isachardot}{\kern0pt}\ {\isacharbrackleft}{\kern0pt}{\isacharbrackright}{\kern0pt}{\isacharparenright}{\kern0pt}{\isacharparenright}{\kern0pt}\ \isavar{{\isasymDelta}}\ {\isacharparenleft}{\kern0pt}\isaconst{lvgAnte}\ \isavar{Rv}\ {\isacharparenleft}{\kern0pt}\isaconst{lvgKU}\ \isavar{Rv}{\isacharparenright}{\kern0pt}\ {\isacharparenleft}{\kern0pt}\isaconst{lvgKH}\ \isavar{Rv}{\isacharparenright}{\kern0pt}\ {\isadigit{1}}{\isadigit{0}}\ {\isacharbrackleft}{\kern0pt}\isavar{u}{\isacharcomma}{\kern0pt}\ \isaconst{tc{\isadigit{0}}{\isacharunderscore}{\kern0pt}W}\ \isaconst{tc{\isadigit{0}}{\isacharunderscore}{\kern0pt}cS}\ \isavar{y}{\isacharbrackright}{\kern0pt}{\isacharparenright}{\kern0pt}{\isasymrbrakk}\ {\isasymLongrightarrow}\ \isaconst{prf{\isacharunderscore}{\kern0pt}derives{\isachardot}{\kern0pt}entails}\ {\isacharparenleft}{\kern0pt}\isaconst{sri{\isacharunderscore}{\kern0pt}host{\isachardot}{\kern0pt}sri{\isacharunderscore}{\kern0pt}derives}\ {\isacharbraceleft}{\kern0pt}{\isadigit{1}}{\isadigit{0}}{\isacharcomma}{\kern0pt}\ {\isadigit{1}}{\isadigit{1}}{\isacharbraceright}{\kern0pt}\ \isaconst{lvnAr}\ {\isacharparenleft}{\kern0pt}\isaconst{lvgAnte}\ \isavar{Rv}\ {\isacharparenleft}{\kern0pt}\isaconst{lvgKU}\ \isavar{Rv}{\isacharparenright}{\kern0pt}\ {\isacharparenleft}{\kern0pt}\isaconst{lvgKH}\ \isavar{Rv}{\isacharparenright}{\kern0pt}{\isacharparenright}{\kern0pt}\ {\isacharparenleft}{\kern0pt}\isaconst{sri{\isacharunderscore}{\kern0pt}tab{\isachardot}{\kern0pt}sgf{\isacharunderscore}{\kern0pt}gfix}\ {\isacharbraceleft}{\kern0pt}{\isadigit{1}}{\isadigit{0}}{\isacharcomma}{\kern0pt}\ {\isadigit{1}}{\isadigit{1}}{\isacharbraceright}{\kern0pt}\ \isaconst{lvnAr}{\isacharparenright}{\kern0pt}\ {\isacharparenleft}{\kern0pt}{\isasymlambda}{\isacharunderscore}{\kern0pt}\ {\isacharunderscore}{\kern0pt}{\isachardot}{\kern0pt}\ {\isacharbrackleft}{\kern0pt}{\isacharbrackright}{\kern0pt}{\isacharparenright}{\kern0pt}{\isacharparenright}{\kern0pt}\ \isavar{{\isasymDelta}}\ {\isacharparenleft}{\kern0pt}\isaconst{tc{\isadigit{0}}{\isacharunderscore}{\kern0pt}Set}\ \isavar{y}{\isacharparenright}{\kern0pt}}%
}%
\SNIP{SIGA-Paper-Statements:thm:tc0-V-laneg+1-0}{%
\isakeywordONE{thm}\isamarkupfalse%
\ tc{\isadigit{0}}{\isacharunderscore}{\kern0pt}V{\isacharunderscore}{\kern0pt}laneg%
\isanewline%
}%
\SNIP{SIGA-Paper-Statements:thm:tc0-V-laneg+1-1}{%
\isa{{\isasymlbrakk}\isaconst{lvg}\ \isavar{Rv}\ \isavar{Ltv}\ \isavar{Dv}{\isacharsemicolon}{\kern0pt}\ \isaconst{wfcW}\ {\isacharparenleft}{\kern0pt}\isaconst{wftx}\ {\isacharbraceleft}{\kern0pt}{\isadigit{1}}{\isadigit{0}}{\isacharcomma}{\kern0pt}\ {\isadigit{1}}{\isadigit{1}}{\isacharbraceright}{\kern0pt}{\isacharparenright}{\kern0pt}\ \isavar{{\isasymGamma}}{\isacharsemicolon}{\kern0pt}\ \isaconst{wft}\ \isavar{u}{\isacharsemicolon}{\kern0pt}\ \isaconst{prf{\isacharunderscore}{\kern0pt}derives{\isachardot}{\kern0pt}entails}\ {\isacharparenleft}{\kern0pt}\isaconst{sri{\isacharunderscore}{\kern0pt}host{\isachardot}{\kern0pt}sri{\isacharunderscore}{\kern0pt}derives}\ {\isacharbraceleft}{\kern0pt}{\isadigit{1}}{\isadigit{0}}{\isacharcomma}{\kern0pt}\ {\isadigit{1}}{\isadigit{1}}{\isacharbraceright}{\kern0pt}\ \isaconst{lvnAr}\ {\isacharparenleft}{\kern0pt}\isaconst{lvgAnte}\ \isavar{Rv}\ {\isacharparenleft}{\kern0pt}\isaconst{lvgKU}\ \isavar{Rv}{\isacharparenright}{\kern0pt}\ {\isacharparenleft}{\kern0pt}\isaconst{lvgKH}\ \isavar{Rv}{\isacharparenright}{\kern0pt}{\isacharparenright}{\kern0pt}\ {\isacharparenleft}{\kern0pt}\isaconst{sri{\isacharunderscore}{\kern0pt}tab{\isachardot}{\kern0pt}sgf{\isacharunderscore}{\kern0pt}gfix}\ {\isacharbraceleft}{\kern0pt}{\isadigit{1}}{\isadigit{0}}{\isacharcomma}{\kern0pt}\ {\isadigit{1}}{\isadigit{1}}{\isacharbraceright}{\kern0pt}\ \isaconst{lvnAr}{\isacharparenright}{\kern0pt}\ {\isacharparenleft}{\kern0pt}{\isasymlambda}{\isacharunderscore}{\kern0pt}\ {\isacharunderscore}{\kern0pt}{\isachardot}{\kern0pt}\ {\isacharbrackleft}{\kern0pt}{\isacharbrackright}{\kern0pt}{\isacharparenright}{\kern0pt}{\isacharparenright}{\kern0pt}\ \isavar{{\isasymGamma}}\ {\isacharparenleft}{\kern0pt}\isavar{u}\ \isactrlbold N{\isacharparenright}{\kern0pt}{\isasymrbrakk}\ {\isasymLongrightarrow}\ \isaconst{prf{\isacharunderscore}{\kern0pt}derives{\isachardot}{\kern0pt}entails}\ {\isacharparenleft}{\kern0pt}\isaconst{sri{\isacharunderscore}{\kern0pt}host{\isachardot}{\kern0pt}sri{\isacharunderscore}{\kern0pt}derives}\ {\isacharbraceleft}{\kern0pt}{\isadigit{1}}{\isadigit{0}}{\isacharcomma}{\kern0pt}\ {\isadigit{1}}{\isadigit{1}}{\isacharbraceright}{\kern0pt}\ \isaconst{lvnAr}\ {\isacharparenleft}{\kern0pt}\isaconst{lvgAnte}\ \isavar{Rv}\ {\isacharparenleft}{\kern0pt}\isaconst{lvgKU}\ \isavar{Rv}{\isacharparenright}{\kern0pt}\ {\isacharparenleft}{\kern0pt}\isaconst{lvgKH}\ \isavar{Rv}{\isacharparenright}{\kern0pt}{\isacharparenright}{\kern0pt}\ {\isacharparenleft}{\kern0pt}\isaconst{sri{\isacharunderscore}{\kern0pt}tab{\isachardot}{\kern0pt}sgf{\isacharunderscore}{\kern0pt}gfix}\ {\isacharbraceleft}{\kern0pt}{\isadigit{1}}{\isadigit{0}}{\isacharcomma}{\kern0pt}\ {\isadigit{1}}{\isadigit{1}}{\isacharbraceright}{\kern0pt}\ \isaconst{lvnAr}{\isacharparenright}{\kern0pt}\ {\isacharparenleft}{\kern0pt}{\isasymlambda}{\isacharunderscore}{\kern0pt}\ {\isacharunderscore}{\kern0pt}{\isachardot}{\kern0pt}\ {\isacharbrackleft}{\kern0pt}{\isacharbrackright}{\kern0pt}{\isacharparenright}{\kern0pt}{\isacharparenright}{\kern0pt}\ \isavar{{\isasymGamma}}\ {\isacharparenleft}{\kern0pt}\isaconst{tc{\isadigit{0}}{\isacharunderscore}{\kern0pt}Set}\ {\isacharparenleft}{\kern0pt}\isaconst{tc{\isadigit{0}}{\isacharunderscore}{\kern0pt}tc}\ \isavar{u}\ \isaconst{tc{\isadigit{0}}{\isacharunderscore}{\kern0pt}cS}{\isacharparenright}{\kern0pt}{\isacharparenright}{\kern0pt}}%
}%
\SNIP{SIGA-Paper-Statements:thm:tc0-V-foundg+1-0}{%
\isakeywordONE{thm}\isamarkupfalse%
\ tc{\isadigit{0}}{\isacharunderscore}{\kern0pt}V{\isacharunderscore}{\kern0pt}foundg%
\isanewline%
}%
\SNIP{SIGA-Paper-Statements:thm:tc0-V-foundg+1-1}{%
\isa{{\isasymlbrakk}\isaconst{lvg}\ \isavar{Rv}\ \isavar{Ltv}\ \isavar{Dv}{\isacharsemicolon}{\kern0pt}\ \isaconst{wfcW}\ {\isacharparenleft}{\kern0pt}\isaconst{wftx}\ {\isacharbraceleft}{\kern0pt}{\isadigit{1}}{\isadigit{0}}{\isacharcomma}{\kern0pt}\ {\isadigit{1}}{\isadigit{1}}{\isacharbraceright}{\kern0pt}{\isacharparenright}{\kern0pt}\ \isavar{{\isasymGamma}}{\isacharsemicolon}{\kern0pt}\ \isaconst{wft}\ \isavar{u}{\isacharsemicolon}{\kern0pt}\ \isaconst{prf{\isacharunderscore}{\kern0pt}derives{\isachardot}{\kern0pt}entails}\ {\isacharparenleft}{\kern0pt}\isaconst{sri{\isacharunderscore}{\kern0pt}host{\isachardot}{\kern0pt}sri{\isacharunderscore}{\kern0pt}derives}\ {\isacharbraceleft}{\kern0pt}{\isadigit{1}}{\isadigit{0}}{\isacharcomma}{\kern0pt}\ {\isadigit{1}}{\isadigit{1}}{\isacharbraceright}{\kern0pt}\ \isaconst{lvnAr}\ {\isacharparenleft}{\kern0pt}\isaconst{lvgAnte}\ \isavar{Rv}\ {\isacharparenleft}{\kern0pt}\isaconst{lvgKU}\ \isavar{Rv}{\isacharparenright}{\kern0pt}\ {\isacharparenleft}{\kern0pt}\isaconst{lvgKH}\ \isavar{Rv}{\isacharparenright}{\kern0pt}{\isacharparenright}{\kern0pt}\ {\isacharparenleft}{\kern0pt}\isaconst{sri{\isacharunderscore}{\kern0pt}tab{\isachardot}{\kern0pt}sgf{\isacharunderscore}{\kern0pt}gfix}\ {\isacharbraceleft}{\kern0pt}{\isadigit{1}}{\isadigit{0}}{\isacharcomma}{\kern0pt}\ {\isadigit{1}}{\isadigit{1}}{\isacharbraceright}{\kern0pt}\ \isaconst{lvnAr}{\isacharparenright}{\kern0pt}\ {\isacharparenleft}{\kern0pt}{\isasymlambda}{\isacharunderscore}{\kern0pt}\ {\isacharunderscore}{\kern0pt}{\isachardot}{\kern0pt}\ {\isacharbrackleft}{\kern0pt}{\isacharbrackright}{\kern0pt}{\isacharparenright}{\kern0pt}{\isacharparenright}{\kern0pt}\ \isavar{{\isasymGamma}}\ {\isacharparenleft}{\kern0pt}\isavar{u}\ \isactrlbold N{\isacharparenright}{\kern0pt}{\isasymrbrakk}\ {\isasymLongrightarrow}\ \isaconst{prf{\isacharunderscore}{\kern0pt}derives{\isachardot}{\kern0pt}entails}\ {\isacharparenleft}{\kern0pt}\isaconst{sri{\isacharunderscore}{\kern0pt}host{\isachardot}{\kern0pt}sri{\isacharunderscore}{\kern0pt}derives}\ {\isacharbraceleft}{\kern0pt}{\isadigit{1}}{\isadigit{0}}{\isacharcomma}{\kern0pt}\ {\isadigit{1}}{\isadigit{1}}{\isacharbraceright}{\kern0pt}\ \isaconst{lvnAr}\ {\isacharparenleft}{\kern0pt}\isaconst{lvgAnte}\ \isavar{Rv}\ {\isacharparenleft}{\kern0pt}\isaconst{lvgKU}\ \isavar{Rv}{\isacharparenright}{\kern0pt}\ {\isacharparenleft}{\kern0pt}\isaconst{lvgKH}\ \isavar{Rv}{\isacharparenright}{\kern0pt}{\isacharparenright}{\kern0pt}\ {\isacharparenleft}{\kern0pt}\isaconst{sri{\isacharunderscore}{\kern0pt}tab{\isachardot}{\kern0pt}sgf{\isacharunderscore}{\kern0pt}gfix}\ {\isacharbraceleft}{\kern0pt}{\isadigit{1}}{\isadigit{0}}{\isacharcomma}{\kern0pt}\ {\isadigit{1}}{\isadigit{1}}{\isacharbraceright}{\kern0pt}\ \isaconst{lvnAr}{\isacharparenright}{\kern0pt}\ {\isacharparenleft}{\kern0pt}{\isasymlambda}{\isacharunderscore}{\kern0pt}\ {\isacharunderscore}{\kern0pt}{\isachardot}{\kern0pt}\ {\isacharbrackleft}{\kern0pt}{\isacharbrackright}{\kern0pt}{\isacharparenright}{\kern0pt}{\isacharparenright}{\kern0pt}\ \isavar{{\isasymGamma}}\ {\isacharparenleft}{\kern0pt}\isaconst{sri{\isacharunderscore}{\kern0pt}tab{\isachardot}{\kern0pt}sri{\isacharunderscore}{\kern0pt}F}\ {\isadigit{1}}{\isadigit{0}}\ {\isacharbrackleft}{\kern0pt}\isavar{u}{\isacharcomma}{\kern0pt}\ \isaconst{tc{\isadigit{0}}{\isacharunderscore}{\kern0pt}W}\ \isaconst{tc{\isadigit{0}}{\isacharunderscore}{\kern0pt}cS}\ {\isacharparenleft}{\kern0pt}\isaconst{tc{\isadigit{0}}{\isacharunderscore}{\kern0pt}tc}\ \isavar{u}\ \isaconst{tc{\isadigit{0}}{\isacharunderscore}{\kern0pt}cS}{\isacharparenright}{\kern0pt}{\isacharbrackright}{\kern0pt}\ \isaconst{tc{\isadigit{0}}{\isacharunderscore}{\kern0pt}bot}{\isacharparenright}{\kern0pt}}%
}%
\SNIP{SIGA-Paper-Statements:thm:tcs-mem-all+1-0}{%
\isakeywordONE{thm}\isamarkupfalse%
\ tcs{\isacharunderscore}{\kern0pt}mem{\isacharunderscore}{\kern0pt}all%
\isanewline%
}%
\SNIP{SIGA-Paper-Statements:thm:tcs-mem-all+1-1}{%
\isa{{\isasymlbrakk}\isaconst{lvg}\ \isavar{Rv}\ \isavar{Ltv}\ \isavar{Dv}{\isacharsemicolon}{\kern0pt}\ \isaconst{lvgAccLaw}\ \isavar{Rv}{\isacharsemicolon}{\kern0pt}\ \isaconst{lvgb}\ \isavar{Rv}\ \isavar{Ltv}{\isacharsemicolon}{\kern0pt}\ \isaconst{wfcW}\ {\isacharparenleft}{\kern0pt}\isaconst{wftx}\ {\isacharbraceleft}{\kern0pt}{\isadigit{1}}{\isadigit{0}}{\isacharcomma}{\kern0pt}\ {\isadigit{1}}{\isadigit{1}}{\isacharbraceright}{\kern0pt}{\isacharparenright}{\kern0pt}\ \isavar{{\isasymGamma}}{\isasymrbrakk}\ {\isasymLongrightarrow}\ \isaconst{prf{\isacharunderscore}{\kern0pt}derives{\isachardot}{\kern0pt}entails}\ {\isacharparenleft}{\kern0pt}\isaconst{sri{\isacharunderscore}{\kern0pt}host{\isachardot}{\kern0pt}sri{\isacharunderscore}{\kern0pt}derives}\ {\isacharbraceleft}{\kern0pt}{\isadigit{1}}{\isadigit{0}}{\isacharcomma}{\kern0pt}\ {\isadigit{1}}{\isadigit{1}}{\isacharbraceright}{\kern0pt}\ \isaconst{lvnAr}\ {\isacharparenleft}{\kern0pt}\isaconst{lvgAnte}\ \isavar{Rv}\ {\isacharparenleft}{\kern0pt}\isaconst{lvgKU}\ \isavar{Rv}{\isacharparenright}{\kern0pt}\ {\isacharparenleft}{\kern0pt}\isaconst{lvgKH}\ \isavar{Rv}{\isacharparenright}{\kern0pt}{\isacharparenright}{\kern0pt}\ {\isacharparenleft}{\kern0pt}\isaconst{sri{\isacharunderscore}{\kern0pt}tab{\isachardot}{\kern0pt}sgf{\isacharunderscore}{\kern0pt}gfix}\ {\isacharbraceleft}{\kern0pt}{\isadigit{1}}{\isadigit{0}}{\isacharcomma}{\kern0pt}\ {\isadigit{1}}{\isadigit{1}}{\isacharbraceright}{\kern0pt}\ \isaconst{lvnAr}{\isacharparenright}{\kern0pt}\ {\isacharparenleft}{\kern0pt}{\isasymlambda}{\isacharunderscore}{\kern0pt}\ {\isacharunderscore}{\kern0pt}{\isachardot}{\kern0pt}\ {\isacharbrackleft}{\kern0pt}{\isacharbrackright}{\kern0pt}{\isacharparenright}{\kern0pt}{\isacharparenright}{\kern0pt}\ \isavar{{\isasymGamma}}\ {\isacharparenleft}{\kern0pt}\isactrlbold A\ \isactrlbold {\isasymcdot}\ {\isacharparenleft}{\kern0pt}\isactrlbold {\isasymlambda}{\isacharparenleft}{\kern0pt}\isavar{Rv}\ \isactrlbold {\isasymcdot}\ \isactrlbold v\isactrlsub {\isadigit{0}}\ \isactrlbold {\isasymcdot}\ {\isacharparenleft}{\kern0pt}\isactrlbold n\isavar{b}{\isacharparenright}{\kern0pt}\ \isactrlbold {\isasymlongrightarrow}\ \isaconst{lvgAnte}\ \isavar{Rv}\ {\isacharparenleft}{\kern0pt}\isaconst{lvgKU}\ \isavar{Rv}{\isacharparenright}{\kern0pt}\ {\isacharparenleft}{\kern0pt}\isaconst{lvgKH}\ \isavar{Rv}{\isacharparenright}{\kern0pt}\ {\isadigit{1}}{\isadigit{0}}\ {\isacharbrackleft}{\kern0pt}\isactrlbold n\isavar{b}{\isacharcomma}{\kern0pt}\ \isaconst{tc{\isadigit{0}}{\isacharunderscore}{\kern0pt}W}\ \isaconst{tc{\isadigit{0}}{\isacharunderscore}{\kern0pt}cS}\ {\isacharparenleft}{\kern0pt}\isaconst{tc{\isadigit{0}}{\isacharunderscore}{\kern0pt}tc}\ \isactrlbold v\isactrlsub {\isadigit{0}}\ \isaconst{tc{\isadigit{0}}{\isacharunderscore}{\kern0pt}cS}{\isacharparenright}{\kern0pt}{\isacharbrackright}{\kern0pt}{\isacharparenright}{\kern0pt}{\isacharparenright}{\kern0pt}{\isacharparenright}{\kern0pt}}%
}%
\SNIP{SIGA-Paper-Statements:thm:tcs-mem-allG+1-0}{%
\isakeywordONE{thm}\isamarkupfalse%
\ tcs{\isacharunderscore}{\kern0pt}mem{\isacharunderscore}{\kern0pt}allG%
\isanewline%
}%
\SNIP{SIGA-Paper-Statements:thm:tcs-mem-allG+1-1}{%
\isa{{\isasymlbrakk}\isaconst{lvg}\ \isavar{Rv}\ \isavar{Ltv}\ \isavar{Dv}{\isacharsemicolon}{\kern0pt}\ \isaconst{lvgAccLaw}\ \isavar{Rv}{\isacharsemicolon}{\kern0pt}\ \isaconst{lvgb}\ \isavar{Rv}\ \isavar{Ltv}{\isacharsemicolon}{\kern0pt}\ \isaconst{wfcW}\ {\isacharparenleft}{\kern0pt}\isaconst{wftx}\ {\isacharbraceleft}{\kern0pt}{\isadigit{1}}{\isadigit{0}}{\isacharcomma}{\kern0pt}\ {\isadigit{1}}{\isadigit{1}}{\isacharbraceright}{\kern0pt}{\isacharparenright}{\kern0pt}\ \isavar{{\isasymGamma}}{\isacharsemicolon}{\kern0pt}\ {\isasymAnd}\isabound{f}\ \isabound{w}{\isachardot}{\kern0pt}\ \isabound{f}\ {\isasymdownharpoonleft}\ \isavar{gd}\ \isabound{w}\ {\isacharequal}{\kern0pt}\ \isavar{gd}\ {\isacharparenleft}{\kern0pt}\isabound{f}\ {\isasymdownharpoonleft}\ \isabound{w}{\isacharparenright}{\kern0pt}{\isacharsemicolon}{\kern0pt}\ {\isasymAnd}\isabound{w}{\isachardot}{\kern0pt}\ \isaconst{wft}\ \isabound{w}\ {\isasymLongrightarrow}\ \isaconst{wft}\ {\isacharparenleft}{\kern0pt}\isavar{gd}\ \isabound{w}{\isacharparenright}{\kern0pt}{\isacharsemicolon}{\kern0pt}\ {\isasymAnd}\isabound{{\isasymTheta}}\ \isabound{w}{\isachardot}{\kern0pt}\ \isabound{{\isasymTheta}}\ {\isasymturnstile}\ \isabound{w}\ \isactrlbold N\ {\isasymLongrightarrow}\ \isabound{{\isasymTheta}}\ {\isasymturnstile}\ \isavar{gd}\ \isabound{w}\ \isactrlbold B{\isasymrbrakk}\ {\isasymLongrightarrow}\ \isaconst{prf{\isacharunderscore}{\kern0pt}derives{\isachardot}{\kern0pt}entails}\ {\isacharparenleft}{\kern0pt}\isaconst{sri{\isacharunderscore}{\kern0pt}host{\isachardot}{\kern0pt}sri{\isacharunderscore}{\kern0pt}derives}\ {\isacharbraceleft}{\kern0pt}{\isadigit{1}}{\isadigit{0}}{\isacharcomma}{\kern0pt}\ {\isadigit{1}}{\isadigit{1}}{\isacharbraceright}{\kern0pt}\ \isaconst{lvnAr}\ {\isacharparenleft}{\kern0pt}\isaconst{lvgAnte}\ \isavar{Rv}\ {\isacharparenleft}{\kern0pt}\isaconst{lvgKU}\ \isavar{Rv}{\isacharparenright}{\kern0pt}\ {\isacharparenleft}{\kern0pt}\isaconst{lvgKH}\ \isavar{Rv}{\isacharparenright}{\kern0pt}{\isacharparenright}{\kern0pt}\ {\isacharparenleft}{\kern0pt}\isaconst{sri{\isacharunderscore}{\kern0pt}tab{\isachardot}{\kern0pt}sgf{\isacharunderscore}{\kern0pt}gfix}\ {\isacharbraceleft}{\kern0pt}{\isadigit{1}}{\isadigit{0}}{\isacharcomma}{\kern0pt}\ {\isadigit{1}}{\isadigit{1}}{\isacharbraceright}{\kern0pt}\ \isaconst{lvnAr}{\isacharparenright}{\kern0pt}\ {\isacharparenleft}{\kern0pt}{\isasymlambda}{\isacharunderscore}{\kern0pt}\ {\isacharunderscore}{\kern0pt}{\isachardot}{\kern0pt}\ {\isacharbrackleft}{\kern0pt}{\isacharbrackright}{\kern0pt}{\isacharparenright}{\kern0pt}{\isacharparenright}{\kern0pt}\ \isavar{{\isasymGamma}}\ {\isacharparenleft}{\kern0pt}\isactrlbold A\ \isactrlbold {\isasymcdot}\ {\isacharparenleft}{\kern0pt}\isactrlbold {\isasymlambda}{\isacharparenleft}{\kern0pt}\isavar{gd}\ \isactrlbold v\isactrlsub {\isadigit{0}}\ \isactrlbold {\isasymand}\ \isavar{Rv}\ \isactrlbold {\isasymcdot}\ \isactrlbold v\isactrlsub {\isadigit{0}}\ \isactrlbold {\isasymcdot}\ {\isacharparenleft}{\kern0pt}\isactrlbold n\isavar{b}{\isacharparenright}{\kern0pt}\ \isactrlbold {\isasymlongrightarrow}\ \isaconst{lvgAnte}\ \isavar{Rv}\ {\isacharparenleft}{\kern0pt}\isaconst{lvgKU}\ \isavar{Rv}{\isacharparenright}{\kern0pt}\ {\isacharparenleft}{\kern0pt}\isaconst{lvgKH}\ \isavar{Rv}{\isacharparenright}{\kern0pt}\ {\isadigit{1}}{\isadigit{0}}\ {\isacharbrackleft}{\kern0pt}\isactrlbold n\isavar{b}{\isacharcomma}{\kern0pt}\ \isaconst{tc{\isadigit{0}}{\isacharunderscore}{\kern0pt}W}\ \isaconst{tc{\isadigit{0}}{\isacharunderscore}{\kern0pt}cS}\ {\isacharparenleft}{\kern0pt}\isaconst{tc{\isadigit{0}}{\isacharunderscore}{\kern0pt}tc}\ \isactrlbold v\isactrlsub {\isadigit{0}}\ \isaconst{tc{\isadigit{0}}{\isacharunderscore}{\kern0pt}cS}{\isacharparenright}{\kern0pt}{\isacharbrackright}{\kern0pt}{\isacharparenright}{\kern0pt}{\isacharparenright}{\kern0pt}{\isacharparenright}{\kern0pt}}%
}%
\SNIP{SIGA-Paper-Statements:thm:tcs-self-bot+1-0}{%
\isakeywordONE{thm}\isamarkupfalse%
\ tcs{\isacharunderscore}{\kern0pt}self{\isacharunderscore}{\kern0pt}bot%
\isanewline%
}%
\SNIP{SIGA-Paper-Statements:thm:tcs-self-bot+1-1}{%
\isa{{\isasymlbrakk}\isaconst{lvg}\ \isavar{Rv}\ \isavar{Ltv}\ \isavar{Dv}{\isacharsemicolon}{\kern0pt}\ \isaconst{lvgAccLaw}\ \isavar{Rv}{\isacharsemicolon}{\kern0pt}\ \isaconst{wfcW}\ {\isacharparenleft}{\kern0pt}\isaconst{wftx}\ {\isacharbraceleft}{\kern0pt}{\isadigit{1}}{\isadigit{0}}{\isacharcomma}{\kern0pt}\ {\isadigit{1}}{\isadigit{1}}{\isacharbraceright}{\kern0pt}{\isacharparenright}{\kern0pt}\ \isavar{{\isasymGamma}}{\isasymrbrakk}\ {\isasymLongrightarrow}\ \isaconst{prf{\isacharunderscore}{\kern0pt}derives{\isachardot}{\kern0pt}entails}\ {\isacharparenleft}{\kern0pt}\isaconst{sri{\isacharunderscore}{\kern0pt}host{\isachardot}{\kern0pt}sri{\isacharunderscore}{\kern0pt}derives}\ {\isacharbraceleft}{\kern0pt}{\isadigit{1}}{\isadigit{0}}{\isacharcomma}{\kern0pt}\ {\isadigit{1}}{\isadigit{1}}{\isacharbraceright}{\kern0pt}\ \isaconst{lvnAr}\ {\isacharparenleft}{\kern0pt}\isaconst{lvgAnte}\ \isavar{Rv}\ {\isacharparenleft}{\kern0pt}\isaconst{lvgKU}\ \isavar{Rv}{\isacharparenright}{\kern0pt}\ {\isacharparenleft}{\kern0pt}\isaconst{lvgKH}\ \isavar{Rv}{\isacharparenright}{\kern0pt}{\isacharparenright}{\kern0pt}\ {\isacharparenleft}{\kern0pt}\isaconst{sri{\isacharunderscore}{\kern0pt}tab{\isachardot}{\kern0pt}sgf{\isacharunderscore}{\kern0pt}gfix}\ {\isacharbraceleft}{\kern0pt}{\isadigit{1}}{\isadigit{0}}{\isacharcomma}{\kern0pt}\ {\isadigit{1}}{\isadigit{1}}{\isacharbraceright}{\kern0pt}\ \isaconst{lvnAr}{\isacharparenright}{\kern0pt}\ {\isacharparenleft}{\kern0pt}{\isasymlambda}{\isacharunderscore}{\kern0pt}\ {\isacharunderscore}{\kern0pt}{\isachardot}{\kern0pt}\ {\isacharbrackleft}{\kern0pt}{\isacharbrackright}{\kern0pt}{\isacharparenright}{\kern0pt}{\isacharparenright}{\kern0pt}\ {\isacharparenleft}{\kern0pt}\isaconst{lvgTO}\ \isavar{Rv}\ {\isacharparenleft}{\kern0pt}\isaconst{lvgKU}\ \isavar{Rv}{\isacharparenright}{\kern0pt}\ {\isacharparenleft}{\kern0pt}\isaconst{lvgKH}\ \isavar{Rv}{\isacharparenright}{\kern0pt}\ {\isacharparenleft}{\kern0pt}\isactrlbold n\isavar{a}{\isacharparenright}{\kern0pt}\ \isactrlbold {\isasymcdot}\ \isaconst{tc{\isadigit{0}}{\isacharunderscore}{\kern0pt}W}\ \isaconst{tc{\isadigit{0}}{\isacharunderscore}{\kern0pt}cS}\ {\isacharparenleft}{\kern0pt}\isaconst{tc{\isadigit{0}}{\isacharunderscore}{\kern0pt}tc}\ {\isacharparenleft}{\kern0pt}\isactrlbold n\isavar{a}{\isacharparenright}{\kern0pt}\ \isaconst{tc{\isadigit{0}}{\isacharunderscore}{\kern0pt}cS}{\isacharparenright}{\kern0pt}\ {\isasymtriangleright}\ \isavar{{\isasymGamma}}{\isacharparenright}{\kern0pt}\ \isaconst{tc{\isadigit{0}}{\isacharunderscore}{\kern0pt}bot}}%
}%
\SNIP{SIGA-Paper-Statements:thm:tcs-down+1-0}{%
\isakeywordONE{thm}\isamarkupfalse%
\ tcs{\isacharunderscore}{\kern0pt}down%
\isanewline%
}%
\SNIP{SIGA-Paper-Statements:thm:tcs-down+1-1}{%
\isa{{\isasymlbrakk}\isaconst{lvg}\ \isavar{Rv}\ \isavar{Ltv}\ \isavar{Dv}{\isacharsemicolon}{\kern0pt}\ \isaconst{lvgAccLaw}\ \isavar{Rv}{\isacharsemicolon}{\kern0pt}\ \isaconst{wfcW}\ {\isacharparenleft}{\kern0pt}\isaconst{wftx}\ {\isacharbraceleft}{\kern0pt}{\isadigit{1}}{\isadigit{0}}{\isacharcomma}{\kern0pt}\ {\isadigit{1}}{\isadigit{1}}{\isacharbraceright}{\kern0pt}{\isacharparenright}{\kern0pt}\ \isavar{{\isasymGamma}}{\isacharsemicolon}{\kern0pt}\ \isaconst{prf{\isacharunderscore}{\kern0pt}derives{\isachardot}{\kern0pt}entails}\ {\isacharparenleft}{\kern0pt}\isaconst{sri{\isacharunderscore}{\kern0pt}host{\isachardot}{\kern0pt}sri{\isacharunderscore}{\kern0pt}derives}\ {\isacharbraceleft}{\kern0pt}{\isadigit{1}}{\isadigit{0}}{\isacharcomma}{\kern0pt}\ {\isadigit{1}}{\isadigit{1}}{\isacharbraceright}{\kern0pt}\ \isaconst{lvnAr}\ {\isacharparenleft}{\kern0pt}\isaconst{lvgAnte}\ \isavar{Rv}\ {\isacharparenleft}{\kern0pt}\isaconst{lvgKU}\ \isavar{Rv}{\isacharparenright}{\kern0pt}\ {\isacharparenleft}{\kern0pt}\isaconst{lvgKH}\ \isavar{Rv}{\isacharparenright}{\kern0pt}{\isacharparenright}{\kern0pt}\ {\isacharparenleft}{\kern0pt}\isaconst{sri{\isacharunderscore}{\kern0pt}tab{\isachardot}{\kern0pt}sgf{\isacharunderscore}{\kern0pt}gfix}\ {\isacharbraceleft}{\kern0pt}{\isadigit{1}}{\isadigit{0}}{\isacharcomma}{\kern0pt}\ {\isadigit{1}}{\isadigit{1}}{\isacharbraceright}{\kern0pt}\ \isaconst{lvnAr}{\isacharparenright}{\kern0pt}\ {\isacharparenleft}{\kern0pt}{\isasymlambda}{\isacharunderscore}{\kern0pt}\ {\isacharunderscore}{\kern0pt}{\isachardot}{\kern0pt}\ {\isacharbrackleft}{\kern0pt}{\isacharbrackright}{\kern0pt}{\isacharparenright}{\kern0pt}{\isacharparenright}{\kern0pt}\ \isavar{{\isasymGamma}}\ {\isacharparenleft}{\kern0pt}\isavar{Rv}\ \isactrlbold {\isasymcdot}\ {\isacharparenleft}{\kern0pt}\isactrlbold n\isavar{a}{\isacharparenright}{\kern0pt}\ \isactrlbold {\isasymcdot}\ {\isacharparenleft}{\kern0pt}\isactrlbold n\isavar{b}{\isacharparenright}{\kern0pt}{\isacharparenright}{\kern0pt}{\isasymrbrakk}\ {\isasymLongrightarrow}\ \isaconst{prf{\isacharunderscore}{\kern0pt}derives{\isachardot}{\kern0pt}entails}\ {\isacharparenleft}{\kern0pt}\isaconst{sri{\isacharunderscore}{\kern0pt}host{\isachardot}{\kern0pt}sri{\isacharunderscore}{\kern0pt}derives}\ {\isacharbraceleft}{\kern0pt}{\isadigit{1}}{\isadigit{0}}{\isacharcomma}{\kern0pt}\ {\isadigit{1}}{\isadigit{1}}{\isacharbraceright}{\kern0pt}\ \isaconst{lvnAr}\ {\isacharparenleft}{\kern0pt}\isaconst{lvgAnte}\ \isavar{Rv}\ {\isacharparenleft}{\kern0pt}\isaconst{lvgKU}\ \isavar{Rv}{\isacharparenright}{\kern0pt}\ {\isacharparenleft}{\kern0pt}\isaconst{lvgKH}\ \isavar{Rv}{\isacharparenright}{\kern0pt}{\isacharparenright}{\kern0pt}\ {\isacharparenleft}{\kern0pt}\isaconst{sri{\isacharunderscore}{\kern0pt}tab{\isachardot}{\kern0pt}sgf{\isacharunderscore}{\kern0pt}gfix}\ {\isacharbraceleft}{\kern0pt}{\isadigit{1}}{\isadigit{0}}{\isacharcomma}{\kern0pt}\ {\isadigit{1}}{\isadigit{1}}{\isacharbraceright}{\kern0pt}\ \isaconst{lvnAr}{\isacharparenright}{\kern0pt}\ {\isacharparenleft}{\kern0pt}{\isasymlambda}{\isacharunderscore}{\kern0pt}\ {\isacharunderscore}{\kern0pt}{\isachardot}{\kern0pt}\ {\isacharbrackleft}{\kern0pt}{\isacharbrackright}{\kern0pt}{\isacharparenright}{\kern0pt}{\isacharparenright}{\kern0pt}\ \isavar{{\isasymGamma}}\ {\isacharparenleft}{\kern0pt}\isaconst{lvgTO}\ \isavar{Rv}\ {\isacharparenleft}{\kern0pt}\isaconst{lvgKU}\ \isavar{Rv}{\isacharparenright}{\kern0pt}\ {\isacharparenleft}{\kern0pt}\isaconst{lvgKH}\ \isavar{Rv}{\isacharparenright}{\kern0pt}\ {\isacharparenleft}{\kern0pt}\isactrlbold n\isavar{b}{\isacharparenright}{\kern0pt}\ \isactrlbold {\isasymcdot}\ \isaconst{tc{\isadigit{0}}{\isacharunderscore}{\kern0pt}W}\ \isaconst{tc{\isadigit{0}}{\isacharunderscore}{\kern0pt}cS}\ {\isacharparenleft}{\kern0pt}\isaconst{tc{\isadigit{0}}{\isacharunderscore}{\kern0pt}tc}\ {\isacharparenleft}{\kern0pt}\isactrlbold n\isavar{a}{\isacharparenright}{\kern0pt}\ \isaconst{tc{\isadigit{0}}{\isacharunderscore}{\kern0pt}cS}{\isacharparenright}{\kern0pt}{\isacharparenright}{\kern0pt}\ {\isasymand}\ \isaconst{prf{\isacharunderscore}{\kern0pt}derives{\isachardot}{\kern0pt}entails}\ {\isacharparenleft}{\kern0pt}\isaconst{sri{\isacharunderscore}{\kern0pt}host{\isachardot}{\kern0pt}sri{\isacharunderscore}{\kern0pt}derives}\ {\isacharbraceleft}{\kern0pt}{\isadigit{1}}{\isadigit{0}}{\isacharcomma}{\kern0pt}\ {\isadigit{1}}{\isadigit{1}}{\isacharbraceright}{\kern0pt}\ \isaconst{lvnAr}\ {\isacharparenleft}{\kern0pt}\isaconst{lvgAnte}\ \isavar{Rv}\ {\isacharparenleft}{\kern0pt}\isaconst{lvgKU}\ \isavar{Rv}{\isacharparenright}{\kern0pt}\ {\isacharparenleft}{\kern0pt}\isaconst{lvgKH}\ \isavar{Rv}{\isacharparenright}{\kern0pt}{\isacharparenright}{\kern0pt}\ {\isacharparenleft}{\kern0pt}\isaconst{sri{\isacharunderscore}{\kern0pt}tab{\isachardot}{\kern0pt}sgf{\isacharunderscore}{\kern0pt}gfix}\ {\isacharbraceleft}{\kern0pt}{\isadigit{1}}{\isadigit{0}}{\isacharcomma}{\kern0pt}\ {\isadigit{1}}{\isadigit{1}}{\isacharbraceright}{\kern0pt}\ \isaconst{lvnAr}{\isacharparenright}{\kern0pt}\ {\isacharparenleft}{\kern0pt}{\isasymlambda}{\isacharunderscore}{\kern0pt}\ {\isacharunderscore}{\kern0pt}{\isachardot}{\kern0pt}\ {\isacharbrackleft}{\kern0pt}{\isacharbrackright}{\kern0pt}{\isacharparenright}{\kern0pt}{\isacharparenright}{\kern0pt}\ {\isacharparenleft}{\kern0pt}\isaconst{lvgTO}\ \isavar{Rv}\ {\isacharparenleft}{\kern0pt}\isaconst{lvgKU}\ \isavar{Rv}{\isacharparenright}{\kern0pt}\ {\isacharparenleft}{\kern0pt}\isaconst{lvgKH}\ \isavar{Rv}{\isacharparenright}{\kern0pt}\ {\isacharparenleft}{\kern0pt}\isactrlbold n\isavar{a}{\isacharparenright}{\kern0pt}\ \isactrlbold {\isasymcdot}\ \isaconst{tc{\isadigit{0}}{\isacharunderscore}{\kern0pt}W}\ \isaconst{tc{\isadigit{0}}{\isacharunderscore}{\kern0pt}cS}\ {\isacharparenleft}{\kern0pt}\isaconst{tc{\isadigit{0}}{\isacharunderscore}{\kern0pt}tc}\ {\isacharparenleft}{\kern0pt}\isactrlbold n\isavar{a}{\isacharparenright}{\kern0pt}\ \isaconst{tc{\isadigit{0}}{\isacharunderscore}{\kern0pt}cS}{\isacharparenright}{\kern0pt}\ {\isasymtriangleright}\ \isavar{{\isasymGamma}}{\isacharparenright}{\kern0pt}\ \isaconst{tc{\isadigit{0}}{\isacharunderscore}{\kern0pt}bot}}%
}%
\SNIP{SIGA-Paper-Statements:context:rga+77-0}{%
\isakeywordONE{context}\isamarkupfalse%
\ rga%
}%
\SNIP{SIGA-Paper-Statements:thm:lo4-not-Con0-0}{%
\isakeywordONE{thm}\isamarkupfalse%
\ lo{\isadigit{4}}{\isacharunderscore}{\kern0pt}not{\isacharunderscore}{\kern0pt}Con{\isadigit{0}}%
\isanewline%
}%
\SNIP{SIGA-Paper-Statements:thm:lo4-not-Con0-1}{%
\isa{{\isasymnot}\ \isaconst{prf{\isacharunderscore}{\kern0pt}derives{\isachardot}{\kern0pt}entails}\ {\isacharparenleft}{\kern0pt}\isaconst{sri{\isacharunderscore}{\kern0pt}host{\isachardot}{\kern0pt}sri{\isacharunderscore}{\kern0pt}derives}\ {\isacharbraceleft}{\kern0pt}{\isadigit{1}}{\isadigit{0}}{\isacharcomma}{\kern0pt}\ {\isadigit{1}}{\isadigit{1}}{\isacharbraceright}{\kern0pt}\ \isaconst{lvnAr}\ {\isacharparenleft}{\kern0pt}\isaconst{lvnAnte}\ \isaconst{lvnKU}\ \isaconst{lvnKH}{\isacharparenright}{\kern0pt}\ {\isacharparenleft}{\kern0pt}\isaconst{sri{\isacharunderscore}{\kern0pt}tab{\isachardot}{\kern0pt}sgf{\isacharunderscore}{\kern0pt}gfix}\ {\isacharbraceleft}{\kern0pt}{\isadigit{1}}{\isadigit{0}}{\isacharcomma}{\kern0pt}\ {\isadigit{1}}{\isadigit{1}}{\isacharbraceright}{\kern0pt}\ \isaconst{lvnAr}{\isacharparenright}{\kern0pt}\ {\isacharparenleft}{\kern0pt}{\isasymlambda}{\isacharunderscore}{\kern0pt}\ {\isacharunderscore}{\kern0pt}{\isachardot}{\kern0pt}\ {\isacharbrackleft}{\kern0pt}{\isacharbrackright}{\kern0pt}{\isacharparenright}{\kern0pt}{\isacharparenright}{\kern0pt}\ {\isasymemptyset}\ {\isacharparenleft}{\kern0pt}\isactrlbold A\ \isactrlbold {\isasymcdot}\ {\isacharparenleft}{\kern0pt}\isactrlbold {\isasymlambda}{\isacharparenleft}{\kern0pt}\isactrlbold {\isasymnot}\isaconst{iChkD}\ {\isacharparenleft}{\kern0pt}\isaconst{drvChkIdxG}\ {\isacharparenleft}{\kern0pt}\isaconst{hostL}\ {\isacharparenleft}{\kern0pt}\isaconst{finMemIdx}\ {\isacharbrackleft}{\kern0pt}{\isadigit{1}}{\isadigit{0}}{\isacharcomma}{\kern0pt}\ {\isadigit{1}}{\isadigit{1}}{\isacharbrackright}{\kern0pt}{\isacharparenright}{\kern0pt}\ {\isacharparenleft}{\kern0pt}\isaconst{finTabIdx}\ {\isacharbrackleft}{\kern0pt}{\isadigit{1}}{\isadigit{0}}{\isacharcomma}{\kern0pt}\ {\isadigit{1}}{\isadigit{1}}{\isacharbrackright}{\kern0pt}\ \isaconst{lvnAr}{\isacharparenright}{\kern0pt}\ {\isacharparenleft}{\kern0pt}\isaconst{finTabIdx}\ {\isacharbrackleft}{\kern0pt}{\isadigit{1}}{\isadigit{0}}{\isacharcomma}{\kern0pt}\ {\isadigit{1}}{\isadigit{1}}{\isacharbrackright}{\kern0pt}\ {\isacharparenleft}{\kern0pt}{\isasymlambda}\isabound{k}{\isachardot}{\kern0pt}\ {\isasymlbrace}\isaconst{lvnAnte}\ \isaconst{lvnKU}\ \isaconst{lvnKH}\ \isabound{k}\ {\isacharparenleft}{\kern0pt}\isaconst{map}\ \isaconst{trmVar}\ {\isacharbrackleft}{\kern0pt}{\isadigit{0}}{\isachardot}{\kern0pt}{\isachardot}{\kern0pt}{\isacharless}{\kern0pt}\isaconst{lvnAr}\ \isabound{k}{\isacharbrackright}{\kern0pt}{\isacharparenright}{\kern0pt}{\isasymrbrace}{\isacharparenright}{\kern0pt}{\isacharparenright}{\kern0pt}\ {\isacharparenleft}{\kern0pt}\isaconst{hostLx}\ {\isacharparenleft}{\kern0pt}\isaconst{finMemIdx}\ {\isacharbrackleft}{\kern0pt}{\isadigit{1}}{\isadigit{0}}{\isacharcomma}{\kern0pt}\ {\isadigit{1}}{\isadigit{1}}{\isacharbrackright}{\kern0pt}{\isacharparenright}{\kern0pt}\ {\isacharparenleft}{\kern0pt}\isaconst{chkGfixXIdx}\ {\isacharparenleft}{\kern0pt}\isaconst{miG}\ {\isacharparenleft}{\kern0pt}\isaconst{finMemIdx}\ {\isacharbrackleft}{\kern0pt}{\isadigit{1}}{\isadigit{0}}{\isacharcomma}{\kern0pt}\ {\isadigit{1}}{\isadigit{1}}{\isacharbrackright}{\kern0pt}{\isacharparenright}{\kern0pt}{\isacharparenright}{\kern0pt}\ {\isacharparenleft}{\kern0pt}\isaconst{finTabIdx}\ {\isacharbrackleft}{\kern0pt}{\isadigit{1}}{\isadigit{0}}{\isacharcomma}{\kern0pt}\ {\isadigit{1}}{\isadigit{1}}{\isacharbrackright}{\kern0pt}\ \isaconst{lvnAr}{\isacharparenright}{\kern0pt}\ {\isacharparenleft}{\kern0pt}\isaconst{wftXdIdx}\ {\isacharparenleft}{\kern0pt}\isaconst{miG}\ {\isacharparenleft}{\kern0pt}\isaconst{finMemIdx}\ {\isacharbrackleft}{\kern0pt}{\isadigit{1}}{\isadigit{0}}{\isacharcomma}{\kern0pt}\ {\isadigit{1}}{\isadigit{1}}{\isacharbrackright}{\kern0pt}{\isacharparenright}{\kern0pt}{\isacharparenright}{\kern0pt}{\isacharparenright}{\kern0pt}{\isacharparenright}{\kern0pt}{\isacharparenright}{\kern0pt}{\isacharparenright}{\kern0pt}{\isacharparenright}{\kern0pt}\ \isactrlbold v\isactrlsub {\isadigit{0}}\ \isaconst{cEq{\isadigit{0}}{\isadigit{1}}}{\isacharparenright}{\kern0pt}{\isacharparenright}{\kern0pt}{\isacharparenright}{\kern0pt}}%
}%
\SNIP{SIGA-Paper-Statements:thm:sgcw-rd-0}{%
\isakeywordONE{thm}\isamarkupfalse%
\ sgcw{\isacharunderscore}{\kern0pt}rd%
\isanewline%
}%
\SNIP{SIGA-Paper-Statements:thm:sgcw-rd-1}{%
\isa{\isaconst{cpx}\ {\isacharparenleft}{\kern0pt}\isaconst{pr{\isadigit{2}}fi}\ \isaconst{seqWIdx}\ \isavar{n}\ \isavar{j}{\isacharparenright}{\kern0pt}\ {\isacharequal}{\kern0pt}\ \isaconst{Suc}\ {\isacharparenleft}{\kern0pt}\isaconst{Suc}\ \isavar{j}{\isacharparenright}{\kern0pt}\ {\isasymand}\ \isaconst{ot{\isacharunderscore}{\kern0pt}dec}\ {\isacharparenleft}{\kern0pt}\isaconst{cpy}\ {\isacharparenleft}{\kern0pt}\isaconst{pr{\isadigit{2}}fi}\ \isaconst{seqWIdx}\ \isavar{n}\ \isavar{j}{\isacharparenright}{\kern0pt}{\isacharparenright}{\kern0pt}\ {\isacharequal}{\kern0pt}\ \isaconst{b{\isadigit{8}}{\isadigit{7}}w{\isacharunderscore}{\kern0pt}rho}\ {\isacharparenleft}{\kern0pt}\isaconst{Suc}\ {\isacharparenleft}{\kern0pt}\isaconst{Suc}\ \isavar{j}{\isacharparenright}{\kern0pt}{\isacharparenright}{\kern0pt}\ {\isacharparenleft}{\kern0pt}\isaconst{b{\isadigit{8}}{\isadigit{7}}w{\isacharunderscore}{\kern0pt}seq}\ \isavar{n}\ \isavar{j}{\isacharparenright}{\kern0pt}}%
}%
\SNIP{SIGA-Paper-Statements:thm:sgk-WF-otk-0}{%
\isakeywordONE{thm}\isamarkupfalse%
\ sgk{\isacharunderscore}{\kern0pt}WF{\isacharunderscore}{\kern0pt}otk%
\isanewline%
}%
\SNIP{SIGA-Paper-Statements:thm:sgk-WF-otk-1}{%
\isa{{\isadigit{0}}\ {\isacharless}{\kern0pt}\ \isavar{k}\ {\isasymLongrightarrow}\ \isaconst{prf{\isacharunderscore}{\kern0pt}derives{\isachardot}{\kern0pt}entails}\ {\isacharparenleft}{\kern0pt}\isaconst{sri{\isacharunderscore}{\kern0pt}host{\isachardot}{\kern0pt}sri{\isacharunderscore}{\kern0pt}derives}\ {\isacharparenleft}{\kern0pt}\isaconst{sgk{\isacharunderscore}{\kern0pt}E}\ \isavar{k}{\isacharparenright}{\kern0pt}\ \isaconst{sgk{\isacharunderscore}{\kern0pt}ar}\ {\isacharparenleft}{\kern0pt}\isaconst{sgk{\isacharunderscore}{\kern0pt}ante}\ \isavar{k}{\isacharparenright}{\kern0pt}\ {\isacharparenleft}{\kern0pt}\isaconst{sri{\isacharunderscore}{\kern0pt}tab{\isachardot}{\kern0pt}sgf{\isacharunderscore}{\kern0pt}gfix}\ {\isacharparenleft}{\kern0pt}\isaconst{sgk{\isacharunderscore}{\kern0pt}E}\ \isavar{k}{\isacharparenright}{\kern0pt}\ \isaconst{sgk{\isacharunderscore}{\kern0pt}ar}{\isacharparenright}{\kern0pt}\ {\isacharparenleft}{\kern0pt}{\isasymlambda}{\isacharunderscore}{\kern0pt}\ {\isacharunderscore}{\kern0pt}{\isachardot}{\kern0pt}\ {\isacharbrackleft}{\kern0pt}{\isacharbrackright}{\kern0pt}{\isacharparenright}{\kern0pt}{\isacharparenright}{\kern0pt}\ {\isasymemptyset}\ {\isacharparenleft}{\kern0pt}\isaconst{trmWF}\ \isaconst{trmNatD}\ {\isacharparenleft}{\kern0pt}\isaconst{oOpCK}\ \isavar{k}{\isacharparenright}{\kern0pt}{\isacharparenright}{\kern0pt}}%
}%
\SNIP{SIGA-Paper-Statements:thm:sgk-B87-lit-0}{%
\isakeywordONE{thm}\isamarkupfalse%
\ sgk{\isacharunderscore}{\kern0pt}B{\isadigit{8}}{\isadigit{7}}{\isacharunderscore}{\kern0pt}lit%
\isanewline%
}%
\SNIP{SIGA-Paper-Statements:thm:sgk-B87-lit-1}{%
\isa{{\isadigit{0}}\ {\isacharless}{\kern0pt}\ \isavar{k}\ {\isasymLongrightarrow}\ \isaconst{prf{\isacharunderscore}{\kern0pt}derives{\isachardot}{\kern0pt}entails}\ {\isacharparenleft}{\kern0pt}\isaconst{sri{\isacharunderscore}{\kern0pt}host{\isachardot}{\kern0pt}sri{\isacharunderscore}{\kern0pt}derives}\ {\isacharparenleft}{\kern0pt}\isaconst{sgk{\isacharunderscore}{\kern0pt}E}\ \isavar{k}{\isacharparenright}{\kern0pt}\ \isaconst{sgk{\isacharunderscore}{\kern0pt}ar}\ {\isacharparenleft}{\kern0pt}\isaconst{sgk{\isacharunderscore}{\kern0pt}ante}\ \isavar{k}{\isacharparenright}{\kern0pt}\ {\isacharparenleft}{\kern0pt}\isaconst{sri{\isacharunderscore}{\kern0pt}tab{\isachardot}{\kern0pt}sgf{\isacharunderscore}{\kern0pt}gfix}\ {\isacharparenleft}{\kern0pt}\isaconst{sgk{\isacharunderscore}{\kern0pt}E}\ \isavar{k}{\isacharparenright}{\kern0pt}\ \isaconst{sgk{\isacharunderscore}{\kern0pt}ar}{\isacharparenright}{\kern0pt}\ {\isacharparenleft}{\kern0pt}{\isasymlambda}{\isacharunderscore}{\kern0pt}\ {\isacharunderscore}{\kern0pt}{\isachardot}{\kern0pt}\ {\isacharbrackleft}{\kern0pt}{\isacharbrackright}{\kern0pt}{\isacharparenright}{\kern0pt}{\isacharparenright}{\kern0pt}\ {\isasymemptyset}\ {\isacharparenleft}{\kern0pt}\isaconst{sgcLit}\ \isavar{k}{\isacharparenright}{\kern0pt}}%
}%
\SNIP{SIGA-Paper-Statements:thm:sgcw-B87W-sc-0}{%
\isakeywordONE{thm}\isamarkupfalse%
\ sgcw{\isacharunderscore}{\kern0pt}B{\isadigit{8}}{\isadigit{7}}W{\isacharunderscore}{\kern0pt}sc%
\isanewline%
}%
\SNIP{SIGA-Paper-Statements:thm:sgcw-B87W-sc-1}{%
\isa{\isaconst{prf{\isacharunderscore}{\kern0pt}derives{\isachardot}{\kern0pt}entails}\ {\isacharparenleft}{\kern0pt}\isaconst{sri{\isacharunderscore}{\kern0pt}host{\isachardot}{\kern0pt}sri{\isacharunderscore}{\kern0pt}derives}\ \isaconst{sc{\isacharunderscore}{\kern0pt}E}\ \isaconst{sc{\isacharunderscore}{\kern0pt}ar}\ {\isacharparenleft}{\kern0pt}\isaconst{sc{\isacharunderscore}{\kern0pt}ante}\ \isaconst{sc{\isacharunderscore}{\kern0pt}AQ}\ \isaconst{sc{\isacharunderscore}{\kern0pt}RQ}{\isacharparenright}{\kern0pt}\ {\isacharparenleft}{\kern0pt}\isaconst{sri{\isacharunderscore}{\kern0pt}tab{\isachardot}{\kern0pt}sgf{\isacharunderscore}{\kern0pt}gfix}\ \isaconst{sc{\isacharunderscore}{\kern0pt}E}\ \isaconst{sc{\isacharunderscore}{\kern0pt}ar}{\isacharparenright}{\kern0pt}\ {\isacharparenleft}{\kern0pt}{\isasymlambda}{\isacharunderscore}{\kern0pt}\ {\isacharunderscore}{\kern0pt}{\isachardot}{\kern0pt}\ {\isacharbrackleft}{\kern0pt}{\isacharbrackright}{\kern0pt}{\isacharparenright}{\kern0pt}{\isacharparenright}{\kern0pt}\ {\isasymemptyset}\ \isaconst{sgcWLit}}%
}%
\SNIP{SIGA-Paper-Statements:thm:b87-terminates-0}{%
\isakeywordONE{thm}\isamarkupfalse%
\ b{\isadigit{8}}{\isadigit{7}}{\isacharunderscore}{\kern0pt}terminates%
\isanewline%
}%
\SNIP{SIGA-Paper-Statements:thm:b87-terminates-1}{%
\isa{{\isasymexists}\isabound{j}{\isachardot}{\kern0pt}\ \isaconst{b{\isadigit{8}}{\isadigit{7}}{\isacharunderscore}{\kern0pt}seq}\ \isavar{k}\ \isavar{n}\ \isabound{j}\ {\isacharequal}{\kern0pt}\ \isaconst{OZ}}%
}%
\SNIP{SIGA-Paper-Statements:thm:b87w-terminates-0}{%
\isakeywordONE{thm}\isamarkupfalse%
\ b{\isadigit{8}}{\isadigit{7}}w{\isacharunderscore}{\kern0pt}terminates%
\isanewline%
}%
\SNIP{SIGA-Paper-Statements:thm:b87w-terminates-1}{%
\isa{{\isasymexists}\isabound{j}{\isachardot}{\kern0pt}\ \isaconst{b{\isadigit{8}}{\isadigit{7}}w{\isacharunderscore}{\kern0pt}seq}\ \isavar{n}\ \isabound{j}\ {\isacharequal}{\kern0pt}\ \isaconst{WZ}}%
}%
\SNIP{SIGA-Paper-Statements:context:sri-sound+7-0}{%
\isakeywordONE{context}\isamarkupfalse%
\ sri{\isacharunderscore}{\kern0pt}sound%
}%
\SNIP{SIGA-Paper-Statements:thm:sri-ri-not-refuted-0}{%
\isakeywordONE{thm}\isamarkupfalse%
\ sri{\isacharunderscore}{\kern0pt}ri{\isacharunderscore}{\kern0pt}not{\isacharunderscore}{\kern0pt}refuted%
\isanewline%
}%
\SNIP{SIGA-Paper-Statements:thm:sri-ri-not-refuted-1}{%
\isa{\isavar{k}\ {\isasymin}\ \isafree{E}\ {\isasymLongrightarrow}\ {\isasymnot}\ {\isasymemptyset}\ {\isasymturnstile}\ \isactrlbold {\isasymnot}\isaconst{sri{\isacharunderscore}{\kern0pt}F}\ \isavar{k}\ \isavar{ts}\ \isavar{b}}%
}%
\SNIP{SIGA-Paper-Statements:context:gcalc-sig-0}{%
\isakeywordONE{context}\isamarkupfalse%
\ gcalc{\isacharunderscore}{\kern0pt}sig%
}%
\SNIP{SIGA-Paper-Statements:thm:ir-impI-bool-0}{%
\isakeywordONE{thm}\isamarkupfalse%
\ ir{\isacharunderscore}{\kern0pt}impI{\isacharunderscore}{\kern0pt}bool%
\isanewline%
}%
\SNIP{SIGA-Paper-Statements:thm:ir-impI-bool-1}{%
\isa{{\isasymlbrakk}\isavar{{\isasymGamma}}\ {\isasymturnstile}\ \isavar{a}\ \isactrlbold B{\isacharsemicolon}{\kern0pt}\ \isavar{a}\ {\isasymtriangleright}\ \isavar{{\isasymGamma}}\ {\isasymturnstile}\ \isavar{c}{\isasymrbrakk}\ {\isasymLongrightarrow}\ \isavar{{\isasymGamma}}\ {\isasymturnstile}\ \isavar{a}\ \isactrlbold {\isasymlongrightarrow}\ \isavar{c}}%
}%
\SNIP{SIGA-Paper-Statements:context:gcalc-sig-beta-0}{%
\isakeywordONE{context}\isamarkupfalse%
\ gcalc{\isacharunderscore}{\kern0pt}sig{\isacharunderscore}{\kern0pt}beta%
}%
\SNIP{SIGA-Paper-Statements:thm:sgv-wpI-allW-0}{%
\isakeywordONE{thm}\isamarkupfalse%
\ sgv{\isacharunderscore}{\kern0pt}wpI{\isacharunderscore}{\kern0pt}allW%
\isanewline%
}%
\SNIP{SIGA-Paper-Statements:thm:sgv-wpI-allW-1}{%
\isa{{\isasymlbrakk}\isaconst{wfcW}\ \isafree{W}\ \isavar{{\isasymGamma}}{\isacharsemicolon}{\kern0pt}\ {\isasymAnd}\isabound{{\isasymDelta}}\ \isabound{j}{\isachardot}{\kern0pt}\ {\isasymlbrakk}\isaconst{wfcW}\ \isafree{W}\ \isabound{{\isasymDelta}}{\isacharsemicolon}{\kern0pt}\ {\isasymAnd}\isabound{{\isasymphi}}{\isachardot}{\kern0pt}\ \isavar{{\isasymGamma}}\ {\isasymturnstile}\ \isabound{{\isasymphi}}\ {\isasymLongrightarrow}\ \isabound{{\isasymDelta}}\ {\isasymturnstile}\ \isabound{{\isasymphi}}{\isacharsemicolon}{\kern0pt}\ \isaconst{wft}\ \isabound{j}{\isacharsemicolon}{\kern0pt}\ \isabound{{\isasymDelta}}\ {\isasymturnstile}\ \isabound{j}\ \isactrlbold N{\isasymrbrakk}\ {\isasymLongrightarrow}\ \isabound{{\isasymDelta}}\ {\isasymturnstile}\ \isaconst{bsub}\ \isabound{j}\ \isavar{b}{\isasymrbrakk}\ {\isasymLongrightarrow}\ \isavar{{\isasymGamma}}\ {\isasymturnstile}\ \isactrlbold A\ \isactrlbold {\isasymcdot}\ {\isacharparenleft}{\kern0pt}\isactrlbold {\isasymlambda}\isavar{b}{\isacharparenright}{\kern0pt}}%
}%
\SNIP{SIGA-Paper-Statements:context:c3x-tr+2-0}{%
\isakeywordONE{context}\isamarkupfalse%
\ c{\isadigit{3}}x{\isacharunderscore}{\kern0pt}tr%
}%
\SNIP{SIGA-Paper-Statements:thm:tc0-found-0}{%
\isakeywordONE{thm}\isamarkupfalse%
\ tc{\isadigit{0}}{\isacharunderscore}{\kern0pt}found%
\isanewline%
}%
\SNIP{SIGA-Paper-Statements:thm:tc0-found-1}{%
\isa{{\isasymlbrakk}{\isadigit{1}}{\isadigit{0}}\ {\isasymin}\ \isafree{E}{\isacharsemicolon}{\kern0pt}\ \isafree{ar}\ {\isadigit{1}}{\isadigit{0}}\ {\isacharequal}{\kern0pt}\ {\isadigit{2}}{\isacharsemicolon}{\kern0pt}\ {\isasymAnd}\isabound{ts}{\isachardot}{\kern0pt}\ \isafree{bnd}\ {\isadigit{1}}{\isadigit{0}}\ \isabound{ts}\ {\isacharequal}{\kern0pt}\ {\isacharbrackleft}{\kern0pt}{\isacharbrackright}{\kern0pt}{\isacharsemicolon}{\kern0pt}\ \isaconst{wfcW}\ {\isacharparenleft}{\kern0pt}\isaconst{wftx}\ \isafree{E}{\isacharparenright}{\kern0pt}\ \isavar{{\isasymGamma}}{\isacharsemicolon}{\kern0pt}\ \isaconst{wft}\ \isavar{u}{\isacharsemicolon}{\kern0pt}\ \isaconst{wft}\ \isavar{c}{\isacharsemicolon}{\kern0pt}\ \isavar{{\isasymGamma}}\ {\isasymturnstile}\ \isaconst{tc{\isadigit{0}}{\isacharunderscore}{\kern0pt}Set}\ {\isacharparenleft}{\kern0pt}\isaconst{tc{\isadigit{0}}{\isacharunderscore}{\kern0pt}tc}\ \isavar{u}\ \isavar{c}{\isacharparenright}{\kern0pt}{\isacharsemicolon}{\kern0pt}\ \isavar{{\isasymGamma}}\ {\isasymturnstile}\ \isavar{u}\ \isactrlbold N{\isacharsemicolon}{\kern0pt}\ \isavar{{\isasymGamma}}\ {\isasymturnstile}\ \isavar{c}\ \isactrlbold N{\isasymrbrakk}\ {\isasymLongrightarrow}\ \isavar{{\isasymGamma}}\ {\isasymturnstile}\ \isaconst{sri{\isacharunderscore}{\kern0pt}F}\ {\isadigit{1}}{\isadigit{0}}\ {\isacharbrackleft}{\kern0pt}\isavar{u}{\isacharcomma}{\kern0pt}\ \isaconst{tc{\isadigit{0}}{\isacharunderscore}{\kern0pt}W}\ \isavar{c}\ {\isacharparenleft}{\kern0pt}\isaconst{tc{\isadigit{0}}{\isacharunderscore}{\kern0pt}tc}\ \isavar{u}\ \isavar{c}{\isacharparenright}{\kern0pt}{\isacharbrackright}{\kern0pt}\ \isaconst{tc{\isadigit{0}}{\isacharunderscore}{\kern0pt}bot}}%
}%
\SNIP{SIGA-Paper-Statements:thm:tc0-Set-intro-0}{%
\isakeywordONE{thm}\isamarkupfalse%
\ tc{\isadigit{0}}{\isacharunderscore}{\kern0pt}Set{\isacharunderscore}{\kern0pt}intro%
\isanewline%
}%
\SNIP{SIGA-Paper-Statements:thm:tc0-Set-intro-1}{%
\isa{{\isasymlbrakk}{\isadigit{1}}{\isadigit{0}}\ {\isasymin}\ \isafree{E}{\isacharsemicolon}{\kern0pt}\ \isafree{ar}\ {\isadigit{1}}{\isadigit{0}}\ {\isacharequal}{\kern0pt}\ {\isadigit{2}}{\isacharsemicolon}{\kern0pt}\ {\isasymAnd}\isabound{ts}{\isachardot}{\kern0pt}\ \isafree{bnd}\ {\isadigit{1}}{\isadigit{0}}\ \isabound{ts}\ {\isacharequal}{\kern0pt}\ {\isacharbrackleft}{\kern0pt}{\isacharbrackright}{\kern0pt}{\isacharsemicolon}{\kern0pt}\ \isaconst{wfcW}\ {\isacharparenleft}{\kern0pt}\isaconst{wftx}\ \isafree{E}{\isacharparenright}{\kern0pt}\ \isavar{{\isasymGamma}}{\isacharsemicolon}{\kern0pt}\ \isaconst{wft}\ \isavar{u}{\isacharsemicolon}{\kern0pt}\ \isaconst{wft}\ \isavar{c}{\isacharsemicolon}{\kern0pt}\ \isavar{{\isasymGamma}}\ {\isasymturnstile}\ \isavar{u}\ \isactrlbold N{\isacharsemicolon}{\kern0pt}\ \isavar{{\isasymGamma}}\ {\isasymturnstile}\ \isavar{c}\ \isactrlbold N{\isacharsemicolon}{\kern0pt}\ {\isasymAnd}\isabound{{\isasymDelta}}\ \isabound{y}{\isachardot}{\kern0pt}\ {\isasymlbrakk}\isaconst{wfcW}\ {\isacharparenleft}{\kern0pt}\isaconst{wftx}\ \isafree{E}{\isacharparenright}{\kern0pt}\ \isabound{{\isasymDelta}}{\isacharsemicolon}{\kern0pt}\ {\isasymAnd}\isabound{{\isasymphi}}{\isachardot}{\kern0pt}\ \isavar{{\isasymGamma}}\ {\isasymturnstile}\ \isabound{{\isasymphi}}\ {\isasymLongrightarrow}\ \isabound{{\isasymDelta}}\ {\isasymturnstile}\ \isabound{{\isasymphi}}{\isacharsemicolon}{\kern0pt}\ \isaconst{wft}\ \isabound{y}{\isacharsemicolon}{\kern0pt}\ \isabound{{\isasymDelta}}\ {\isasymturnstile}\ \isabound{y}\ \isactrlbold N{\isacharsemicolon}{\kern0pt}\ \isabound{{\isasymDelta}}\ {\isasymturnstile}\ \isafree{ante}\ {\isadigit{1}}{\isadigit{0}}\ {\isacharbrackleft}{\kern0pt}\isavar{u}{\isacharcomma}{\kern0pt}\ \isaconst{tc{\isadigit{0}}{\isacharunderscore}{\kern0pt}W}\ \isavar{c}\ \isabound{y}{\isacharbrackright}{\kern0pt}{\isasymrbrakk}\ {\isasymLongrightarrow}\ \isabound{{\isasymDelta}}\ {\isasymturnstile}\ \isaconst{tc{\isadigit{0}}{\isacharunderscore}{\kern0pt}Set}\ \isabound{y}{\isasymrbrakk}\ {\isasymLongrightarrow}\ \isavar{{\isasymGamma}}\ {\isasymturnstile}\ \isaconst{tc{\isadigit{0}}{\isacharunderscore}{\kern0pt}Set}\ {\isacharparenleft}{\kern0pt}\isaconst{tc{\isadigit{0}}{\isacharunderscore}{\kern0pt}tc}\ \isavar{u}\ \isavar{c}{\isacharparenright}{\kern0pt}}%
}%
\SNIP{SIGA-Paper-Statements:thm:tc0-Set-tag-0}{%
\isakeywordONE{thm}\isamarkupfalse%
\ tc{\isadigit{0}}{\isacharunderscore}{\kern0pt}Set{\isacharunderscore}{\kern0pt}tag%
\isanewline%
}%
\SNIP{SIGA-Paper-Statements:thm:tc0-Set-tag-1}{%
\isa{{\isasymlbrakk}{\isadigit{1}}{\isadigit{0}}\ {\isasymin}\ \isafree{E}{\isacharsemicolon}{\kern0pt}\ \isaconst{wfcW}\ {\isacharparenleft}{\kern0pt}\isaconst{wftx}\ \isafree{E}{\isacharparenright}{\kern0pt}\ \isavar{{\isasymGamma}}{\isacharsemicolon}{\kern0pt}\ \isaconst{wft}\ \isavar{y}{\isacharsemicolon}{\kern0pt}\ \isavar{{\isasymGamma}}\ {\isasymturnstile}\ \isaconst{tc{\isadigit{0}}{\isacharunderscore}{\kern0pt}Set}\ \isavar{y}{\isacharsemicolon}{\kern0pt}\ {\isasymAnd}\isabound{{\isasymDelta}}{\isachardot}{\kern0pt}\ \isaconst{entails}\ \isabound{{\isasymDelta}}\ {\isacharparenleft}{\kern0pt}\isavar{y}\ \isactrlbold {\isacharequal}{\kern0pt}\ \isactrlbold {\isadigit{0}}{\isacharparenright}{\kern0pt}\ {\isasymLongrightarrow}\ \isaconst{entails}\ \isabound{{\isasymDelta}}\ \isaconst{tc{\isadigit{0}}{\isacharunderscore}{\kern0pt}bot}{\isacharsemicolon}{\kern0pt}\ {\isasymAnd}\isabound{{\isasymDelta}}\ \isabound{u}\ \isabound{c}{\isachardot}{\kern0pt}\ {\isasymlbrakk}\isaconst{entails}\ \isabound{{\isasymDelta}}\ {\isacharparenleft}{\kern0pt}\isavar{y}\ \isactrlbold {\isacharequal}{\kern0pt}\ \isaconst{tc{\isadigit{0}}{\isacharunderscore}{\kern0pt}tc}\ \isabound{u}\ \isabound{c}{\isacharparenright}{\kern0pt}{\isacharsemicolon}{\kern0pt}\ \isaconst{entails}\ \isabound{{\isasymDelta}}\ {\isacharparenleft}{\kern0pt}\isabound{u}\ \isactrlbold N{\isacharparenright}{\kern0pt}{\isacharsemicolon}{\kern0pt}\ \isaconst{entails}\ \isabound{{\isasymDelta}}\ {\isacharparenleft}{\kern0pt}\isabound{c}\ \isactrlbold N{\isacharparenright}{\kern0pt}{\isasymrbrakk}\ {\isasymLongrightarrow}\ \isaconst{entails}\ \isabound{{\isasymDelta}}\ \isaconst{tc{\isadigit{0}}{\isacharunderscore}{\kern0pt}bot}{\isasymrbrakk}\ {\isasymLongrightarrow}\ \isavar{{\isasymGamma}}\ {\isasymturnstile}\ \isaconst{tc{\isadigit{0}}{\isacharunderscore}{\kern0pt}bot}}%
}%
\SNIP{SIGA-Paper-Statements:context:c3x-trcG+1-0}{%
\isakeywordONE{context}\isamarkupfalse%
\ c{\isadigit{3}}x{\isacharunderscore}{\kern0pt}trcG%
}%
\SNIP{SIGA-Paper-Statements:thm:tc0-walk-out-0}{%
\isakeywordONE{thm}\isamarkupfalse%
\ tc{\isadigit{0}}{\isacharunderscore}{\kern0pt}walk{\isacharunderscore}{\kern0pt}out%
\isanewline%
}%
\SNIP{SIGA-Paper-Statements:thm:tc0-walk-out-1}{%
\isa{{\isasymlbrakk}\isaconst{tc{\isadigit{0}}{\isacharunderscore}{\kern0pt}Gr}\ \isavar{K}\ \isavar{{\isasymphi}}{\isacharsemicolon}{\kern0pt}\ \isaconst{wftx}\ \isafree{E}\ \isavar{M}{\isacharsemicolon}{\kern0pt}\ {\isasymAnd}\isabound{{\isasymDelta}}\ \isabound{m}{\isachardot}{\kern0pt}\ {\isasymlbrakk}\isaconst{wfcW}\ {\isacharparenleft}{\kern0pt}\isaconst{wftx}\ \isafree{E}{\isacharparenright}{\kern0pt}\ \isabound{{\isasymDelta}}{\isacharsemicolon}{\kern0pt}\ \isaconst{c{\isadigit{3}}x{\isacharunderscore}{\kern0pt}CtxExt}\ \isavar{{\isasymGamma}b}\ \isabound{{\isasymDelta}}{\isacharsemicolon}{\kern0pt}\ \isaconst{c{\isadigit{3}}x{\isacharunderscore}{\kern0pt}Nw}\ \isabound{{\isasymDelta}}\ \isabound{m}{\isacharsemicolon}{\kern0pt}\ \isabound{{\isasymDelta}}\ {\isasymturnstile}\ \isaconst{bsub}\ {\isacharparenleft}{\kern0pt}\isaconst{trP}\ \isactrlbold {\isadigit{0}}\ {\isacharparenleft}{\kern0pt}\isaconst{mkAppS}\ \isavar{C}\ {\isacharparenleft}{\kern0pt}\isaconst{trNumC}\ \isabound{m}{\isacharparenright}{\kern0pt}{\isacharparenright}{\kern0pt}\ {\isacharparenleft}{\kern0pt}\isactrlbold n\isaconst{Suc}\ {\isadigit{0}}{\isacharparenright}{\kern0pt}{\isacharparenright}{\kern0pt}\ \isavar{M}{\isasymrbrakk}\ {\isasymLongrightarrow}\ \isabound{{\isasymDelta}}\ {\isasymturnstile}\ \isavar{R}\ \isactrlbold {\isasymcdot}\ \isabound{m}{\isacharsemicolon}{\kern0pt}\ {\isasymAnd}\isabound{{\isasymDelta}}\ \isabound{w}\ \isabound{x}\ \isabound{y}\ \isabound{P}{\isachardot}{\kern0pt}\ {\isasymlbrakk}\isaconst{wfcW}\ {\isacharparenleft}{\kern0pt}\isaconst{wftx}\ \isafree{E}{\isacharparenright}{\kern0pt}\ \isabound{{\isasymDelta}}{\isacharsemicolon}{\kern0pt}\ \isaconst{c{\isadigit{3}}x{\isacharunderscore}{\kern0pt}CtxExt}\ \isavar{{\isasymGamma}b}\ \isabound{{\isasymDelta}}{\isacharsemicolon}{\kern0pt}\ \isaconst{c{\isadigit{3}}x{\isacharunderscore}{\kern0pt}Nw}\ \isabound{{\isasymDelta}}\ \isabound{w}{\isacharsemicolon}{\kern0pt}\ \isaconst{c{\isadigit{3}}x{\isacharunderscore}{\kern0pt}Nw}\ \isabound{{\isasymDelta}}\ \isabound{x}{\isacharsemicolon}{\kern0pt}\ \isaconst{c{\isadigit{3}}x{\isacharunderscore}{\kern0pt}Nw}\ \isabound{{\isasymDelta}}\ \isabound{y}{\isacharsemicolon}{\kern0pt}\ \isaconst{wftx}\ \isafree{E}\ \isabound{P}{\isacharsemicolon}{\kern0pt}\ {\isasymAnd}\isabound{{\isasymTheta}}\ \isabound{v}{\isachardot}{\kern0pt}\ {\isasymlbrakk}\isaconst{wfcW}\ {\isacharparenleft}{\kern0pt}\isaconst{wftx}\ \isafree{E}{\isacharparenright}{\kern0pt}\ \isabound{{\isasymTheta}}{\isacharsemicolon}{\kern0pt}\ {\isasymAnd}\isabound{{\isasymphi}}{\isachardot}{\kern0pt}\ \isabound{{\isasymDelta}}\ {\isasymturnstile}\ \isabound{{\isasymphi}}\ {\isasymLongrightarrow}\ \isabound{{\isasymTheta}}\ {\isasymturnstile}\ \isabound{{\isasymphi}}{\isacharsemicolon}{\kern0pt}\ \isabound{{\isasymTheta}}\ {\isasymturnstile}\ \isabound{P}\ \isactrlbold {\isasymcdot}\ \isabound{v}{\isasymrbrakk}\ {\isasymLongrightarrow}\ \isabound{{\isasymTheta}}\ {\isasymturnstile}\ \isaconst{Tt}\ \isactrlbold {\isasymcdot}\ \isabound{v}{\isacharsemicolon}{\kern0pt}\ {\isasymAnd}\isabound{{\isasymTheta}}\ \isabound{z}{\isachardot}{\kern0pt}\ {\isasymlbrakk}\isaconst{wfcW}\ {\isacharparenleft}{\kern0pt}\isaconst{wftx}\ \isafree{E}{\isacharparenright}{\kern0pt}\ \isabound{{\isasymTheta}}{\isacharsemicolon}{\kern0pt}\ {\isasymAnd}\isabound{{\isasymphi}}{\isachardot}{\kern0pt}\ \isabound{{\isasymDelta}}\ {\isasymturnstile}\ \isabound{{\isasymphi}}\ {\isasymLongrightarrow}\ \isabound{{\isasymTheta}}\ {\isasymturnstile}\ \isabound{{\isasymphi}}{\isacharsemicolon}{\kern0pt}\ \isaconst{c{\isadigit{3}}x{\isacharunderscore}{\kern0pt}Nw}\ \isabound{{\isasymTheta}}\ \isabound{z}{\isacharsemicolon}{\kern0pt}\ \isabound{{\isasymTheta}}\ {\isasymturnstile}\ \isabound{P}\ \isactrlbold {\isasymcdot}\ \isaconst{trP}\ \isactrlbold {\isadigit{0}}\ {\isacharparenleft}{\kern0pt}\isaconst{mkAppS}\ \isavar{C}\ {\isacharparenleft}{\kern0pt}\isaconst{trNumC}\ \isabound{z}{\isacharparenright}{\kern0pt}{\isacharparenright}{\kern0pt}\ {\isacharparenleft}{\kern0pt}\isactrlbold n\isaconst{Suc}\ {\isadigit{0}}{\isacharparenright}{\kern0pt}{\isasymrbrakk}\ {\isasymLongrightarrow}\ \isabound{{\isasymTheta}}\ {\isasymturnstile}\ \isavar{R}\ \isactrlbold {\isasymcdot}\ \isabound{z}{\isacharsemicolon}{\kern0pt}\ \isabound{{\isasymDelta}}\ {\isasymturnstile}\ \isaconst{trEnvP}\ \isabound{P}\ {\isacharparenleft}{\kern0pt}\isaconst{trP}\ \isactrlbold {\isadigit{0}}\ {\isacharparenleft}{\kern0pt}\isaconst{lvpRcO}\ \isavar{C}\ \isabound{w}\ \isabound{x}\ \isabound{y}{\isacharparenright}{\kern0pt}\ {\isacharparenleft}{\kern0pt}\isactrlbold n\isaconst{Suc}\ {\isadigit{0}}{\isacharparenright}{\kern0pt}{\isacharparenright}{\kern0pt}\ {\isasymdownharpoonleft}\ \isaconst{disjL}\ {\isacharparenleft}{\kern0pt}\isaconst{trClauses}\ {\isacharat}{\kern0pt}\ \isaconst{c{\isadigit{3}}xExt}\ \isafree{sps}{\isacharparenright}{\kern0pt}{\isasymrbrakk}\ {\isasymLongrightarrow}\ \isabound{{\isasymDelta}}\ {\isasymturnstile}\ \isaconst{c{\isadigit{3}}xF}\ {\isadigit{1}}{\isadigit{0}}\ {\isacharbrackleft}{\kern0pt}\isabound{w}{\isacharcomma}{\kern0pt}\ \isabound{x}{\isacharbrackright}{\kern0pt}\ {\isacharparenleft}{\kern0pt}\isavar{R}\ \isactrlbold {\isasymcdot}\ \isabound{y}{\isacharparenright}{\kern0pt}{\isasymrbrakk}\ {\isasymLongrightarrow}\ {\isasymforall}\isabound{{\isasymGamma}}\ \isabound{n}\ \isabound{{\isasymrho}}\ \isabound{{\isasymsigma}}\ \isabound{d}{\isachardot}{\kern0pt}\ \isaconst{wfcW}\ {\isacharparenleft}{\kern0pt}\isaconst{wftx}\ \isafree{E}{\isacharparenright}{\kern0pt}\ \isabound{{\isasymGamma}}\ {\isasymlongrightarrow}\ \isaconst{c{\isadigit{3}}x{\isacharunderscore}{\kern0pt}CtxExt}\ \isavar{{\isasymGamma}b}\ \isabound{{\isasymGamma}}\ {\isasymlongrightarrow}\ \isaconst{fresh}\ \isabound{n}\ \isavar{{\isasymphi}}\ {\isasymlongrightarrow}\ \isaconst{wftx}\ \isafree{E}\ \isavar{{\isasymphi}}\ {\isasymlongrightarrow}\ \isaconst{c{\isadigit{3}}x{\isacharunderscore}{\kern0pt}Env}\ \isabound{{\isasymGamma}}\ \isavar{R}\ \isavar{C}\ \isavar{K}\ \isabound{n}\ \isabound{{\isasymrho}}\ \isabound{{\isasymsigma}}\ {\isasymlongrightarrow}\ \isaconst{c{\isadigit{3}}x{\isacharunderscore}{\kern0pt}depth}\ \isavar{{\isasymphi}}\ {\isasymle}\ \isabound{d}\ {\isasymlongrightarrow}\ \isabound{{\isasymGamma}}\ {\isasymturnstile}\ \isaconst{bsub}\ {\isacharparenleft}{\kern0pt}\isaconst{trP}\ \isactrlbold {\isadigit{0}}\ {\isacharparenleft}{\kern0pt}\isaconst{qC}\ \isabound{{\isasymsigma}}\ {\isadigit{0}}\ \isavar{{\isasymphi}}{\isacharparenright}{\kern0pt}\ {\isacharparenleft}{\kern0pt}\isactrlbold n\isaconst{Suc}\ {\isadigit{0}}{\isacharparenright}{\kern0pt}{\isacharparenright}{\kern0pt}\ {\isacharparenleft}{\kern0pt}\isaconst{c{\isadigit{3}}x{\isacharunderscore}{\kern0pt}DN}\ \isavar{M}\ \isabound{d}{\isacharparenright}{\kern0pt}\ {\isasymlongrightarrow}\ \isabound{{\isasymGamma}}\ {\isasymturnstile}\ \isabound{{\isasymrho}}\ {\isasymdownharpoonleft}\ \isavar{{\isasymphi}}}%
}%
\SNIP{SIGA-Paper-Statements:context:c3x-trG-0}{%
\isakeywordONE{context}\isamarkupfalse%
\ c{\isadigit{3}}x{\isacharunderscore}{\kern0pt}trG%
}%
\SNIP{SIGA-Paper-Statements:thm:c3x-DI-0}{%
\isakeywordONE{thm}\isamarkupfalse%
\ c{\isadigit{3}}x{\isacharunderscore}{\kern0pt}DI%
\isanewline%
}%
\SNIP{SIGA-Paper-Statements:thm:c3x-DI-1}{%
\isa{{\isasymlbrakk}\isaconst{wftx}\ \isafree{E}\ \isavar{M}{\isacharsemicolon}{\kern0pt}\ \isaconst{wfcW}\ {\isacharparenleft}{\kern0pt}\isaconst{wftx}\ \isafree{E}{\isacharparenright}{\kern0pt}\ \isavar{{\isasymGamma}}{\isacharsemicolon}{\kern0pt}\ \isavar{{\isasymGamma}}\ {\isasymturnstile}\ \isaconst{Tt}\ \isactrlbold {\isasymcdot}\ \isavar{x}{\isacharsemicolon}{\kern0pt}\ \isavar{{\isasymGamma}}\ {\isasymturnstile}\ \isavar{x}\ \isactrlbold N{\isacharsemicolon}{\kern0pt}\ {\isasymAnd}\isabound{{\isasymDelta}}\ \isabound{z}{\isachardot}{\kern0pt}\ {\isasymlbrakk}\isaconst{wfcW}\ {\isacharparenleft}{\kern0pt}\isaconst{wftx}\ \isafree{E}{\isacharparenright}{\kern0pt}\ \isabound{{\isasymDelta}}{\isacharsemicolon}{\kern0pt}\ {\isasymAnd}\isabound{{\isasymphi}}{\isachardot}{\kern0pt}\ \isavar{{\isasymGamma}}\ {\isasymturnstile}\ \isabound{{\isasymphi}}\ {\isasymLongrightarrow}\ \isabound{{\isasymDelta}}\ {\isasymturnstile}\ \isabound{{\isasymphi}}{\isacharsemicolon}{\kern0pt}\ \isaconst{wft}\ \isabound{z}{\isacharsemicolon}{\kern0pt}\ \isabound{{\isasymDelta}}\ {\isasymturnstile}\ \isabound{z}\ \isactrlbold N{\isacharsemicolon}{\kern0pt}\ \isabound{{\isasymDelta}}\ {\isasymturnstile}\ \isaconst{gsub}\ {\isacharparenleft}{\kern0pt}\isactrlbold {\isasymlambda}\isaconst{c{\isadigit{3}}x{\isacharunderscore}{\kern0pt}DN}\ \isavar{M}\ \isavar{k}{\isacharparenright}{\kern0pt}\ \isabound{z}\ \isafree{Phi}{\isasymrbrakk}\ {\isasymLongrightarrow}\ \isabound{{\isasymDelta}}\ {\isasymturnstile}\ \isaconst{bsub}\ \isabound{z}\ \isavar{M}{\isasymrbrakk}\ {\isasymLongrightarrow}\ \isavar{{\isasymGamma}}\ {\isasymturnstile}\ \isaconst{bsub}\ \isavar{x}\ {\isacharparenleft}{\kern0pt}\isaconst{c{\isadigit{3}}x{\isacharunderscore}{\kern0pt}DN}\ \isavar{M}\ \isavar{k}{\isacharparenright}{\kern0pt}}%
}%
\SNIP{SIGA-Paper-Statements:context:lvgb-0}{%
\isakeywordONE{context}\isamarkupfalse%
\ lvgb%
}%
\SNIP{SIGA-Paper-Statements:thm:lg-B-num-0}{%
\isakeywordONE{thm}\isamarkupfalse%
\ lg{\isacharunderscore}{\kern0pt}B{\isacharunderscore}{\kern0pt}num%
\isanewline%
}%
\SNIP{SIGA-Paper-Statements:thm:lg-B-num-1}{%
\isa{\isavar{{\isasymGamma}}\ {\isasymturnstile}\ \isavar{w}\ \isactrlbold N\ {\isasymLongrightarrow}\ \isavar{{\isasymGamma}}\ {\isasymturnstile}\ \isafree{Rv}\ \isactrlbold {\isasymcdot}\ \isavar{w}\ \isactrlbold {\isasymcdot}\ {\isacharparenleft}{\kern0pt}\isactrlbold n\isavar{b}{\isacharparenright}{\kern0pt}\ \isactrlbold B}%
}%
\SNIP{SIGA-Paper-Statements:context:lvg0+6-0}{%
\isakeywordONE{context}\isamarkupfalse%
\ lvg{\isadigit{0}}%
}%
\SNIP{SIGA-Paper-Statements:thm:lvg-hostK-0}{%
\isakeywordONE{thm}\isamarkupfalse%
\ lvg{\isacharunderscore}{\kern0pt}hostK%
\isanewline%
}%
\SNIP{SIGA-Paper-Statements:thm:lvg-hostK-1}{%
\isa{\isaconst{sgf{\isacharunderscore}{\kern0pt}host}\ {\isacharparenleft}{\kern0pt}{\isasymlambda}{\isacharunderscore}{\kern0pt}{\isachardot}{\kern0pt}\ \isafree{Ltv}{\isacharparenright}{\kern0pt}\ {\isacharparenleft}{\kern0pt}{\isasymlambda}{\isacharunderscore}{\kern0pt}{\isachardot}{\kern0pt}\ \isafree{Rv}{\isacharparenright}{\kern0pt}\ {\isacharbraceleft}{\kern0pt}{\isadigit{1}}{\isadigit{0}}{\isacharcomma}{\kern0pt}\ {\isadigit{1}}{\isadigit{1}}{\isacharbraceright}{\kern0pt}\ \isaconst{lvnAr}\ \isaconst{lvnLv}\ {\isacharparenleft}{\kern0pt}\isaconst{lvgAnte}\ \isafree{Rv}\ {\isacharparenleft}{\kern0pt}\isaconst{lvgKU}\ \isafree{Rv}{\isacharparenright}{\kern0pt}\ {\isacharparenleft}{\kern0pt}\isaconst{lvgKH}\ \isafree{Rv}{\isacharparenright}{\kern0pt}{\isacharparenright}{\kern0pt}}%
}%
\SNIP{SIGA-Paper-Statements:thm:lvo-trcG0g-0}{%
\isakeywordONE{thm}\isamarkupfalse%
\ lvo{\isacharunderscore}{\kern0pt}trcG{\isadigit{0}}g%
\isanewline%
}%
\SNIP{SIGA-Paper-Statements:thm:lvo-trcG0g-1}{%
\isa{\isaconst{wftx}\ {\isacharbraceleft}{\kern0pt}{\isadigit{1}}{\isadigit{0}}{\isacharcomma}{\kern0pt}\ {\isadigit{1}}{\isadigit{1}}{\isacharbraceright}{\kern0pt}\ \isavar{x}\ {\isasymLongrightarrow}\ \isaconst{c{\isadigit{3}}x{\isacharunderscore}{\kern0pt}trcG}\ {\isacharparenleft}{\kern0pt}{\isasymlambda}{\isacharunderscore}{\kern0pt}{\isachardot}{\kern0pt}\ \isafree{Ltv}{\isacharparenright}{\kern0pt}\ {\isacharparenleft}{\kern0pt}{\isasymlambda}{\isacharunderscore}{\kern0pt}{\isachardot}{\kern0pt}\ \isafree{Rv}{\isacharparenright}{\kern0pt}\ {\isacharbraceleft}{\kern0pt}{\isadigit{1}}{\isadigit{0}}{\isacharcomma}{\kern0pt}\ {\isadigit{1}}{\isadigit{1}}{\isacharbraceright}{\kern0pt}\ \isaconst{lvnAr}\ \isaconst{lvnLv}\ {\isacharparenleft}{\kern0pt}\isaconst{lvgAnte}\ \isafree{Rv}\ {\isacharparenleft}{\kern0pt}\isaconst{lvgKU}\ \isafree{Rv}{\isacharparenright}{\kern0pt}\ {\isacharparenleft}{\kern0pt}\isaconst{lvgKH}\ \isafree{Rv}{\isacharparenright}{\kern0pt}{\isacharparenright}{\kern0pt}\ {\isacharparenleft}{\kern0pt}{\isasymlambda}{\isacharunderscore}{\kern0pt}\ {\isacharunderscore}{\kern0pt}{\isachardot}{\kern0pt}\ {\isacharbrackleft}{\kern0pt}{\isacharbrackright}{\kern0pt}{\isacharparenright}{\kern0pt}\ {\isacharparenleft}{\kern0pt}\isaconst{c{\isadigit{3}}xPhi}\ {\isacharparenleft}{\kern0pt}\isaconst{lvgS}\ \isafree{Rv}\ {\isacharparenleft}{\kern0pt}\isaconst{lvgKU}\ \isafree{Rv}{\isacharparenright}{\kern0pt}\ {\isacharparenleft}{\kern0pt}\isaconst{lvgKH}\ \isafree{Rv}{\isacharparenright}{\kern0pt}\ {\isacharparenleft}{\kern0pt}\isaconst{lift}\ {\isadigit{0}}\ {\isadigit{1}}{\isadigit{3}}\ \isavar{x}{\isacharparenright}{\kern0pt}\ {\isacharparenleft}{\kern0pt}\isaconst{lift}\ {\isadigit{0}}\ {\isadigit{1}}{\isadigit{6}}\ \isavar{x}{\isacharparenright}{\kern0pt}{\isacharparenright}{\kern0pt}{\isacharparenright}{\kern0pt}\ {\isacharparenleft}{\kern0pt}\isaconst{lvgS}\ \isafree{Rv}\ {\isacharparenleft}{\kern0pt}\isaconst{lvgKU}\ \isafree{Rv}{\isacharparenright}{\kern0pt}\ {\isacharparenleft}{\kern0pt}\isaconst{lvgKH}\ \isafree{Rv}{\isacharparenright}{\kern0pt}\ {\isacharparenleft}{\kern0pt}\isaconst{lift}\ {\isadigit{0}}\ {\isadigit{1}}{\isadigit{3}}\ \isavar{x}{\isacharparenright}{\kern0pt}\ {\isacharparenleft}{\kern0pt}\isaconst{lift}\ {\isadigit{0}}\ {\isadigit{1}}{\isadigit{6}}\ \isavar{x}{\isacharparenright}{\kern0pt}{\isacharparenright}{\kern0pt}}%
}%
\SNIP{SIGA-Paper-Statements:thm:lvo-trc0g-0}{%
\isakeywordONE{thm}\isamarkupfalse%
\ lvo{\isacharunderscore}{\kern0pt}trc{\isadigit{0}}g%
\isanewline%
}%
\SNIP{SIGA-Paper-Statements:thm:lvo-trc0g-1}{%
\isa{\isaconst{wftx}\ {\isacharbraceleft}{\kern0pt}{\isadigit{1}}{\isadigit{0}}{\isacharcomma}{\kern0pt}\ {\isadigit{1}}{\isadigit{1}}{\isacharbraceright}{\kern0pt}\ \isavar{x}\ {\isasymLongrightarrow}\ \isaconst{c{\isadigit{3}}x{\isacharunderscore}{\kern0pt}trc}\ {\isacharparenleft}{\kern0pt}{\isasymlambda}{\isacharunderscore}{\kern0pt}{\isachardot}{\kern0pt}\ \isafree{Ltv}{\isacharparenright}{\kern0pt}\ {\isacharparenleft}{\kern0pt}{\isasymlambda}{\isacharunderscore}{\kern0pt}{\isachardot}{\kern0pt}\ \isafree{Rv}{\isacharparenright}{\kern0pt}\ {\isacharbraceleft}{\kern0pt}{\isadigit{1}}{\isadigit{0}}{\isacharcomma}{\kern0pt}\ {\isadigit{1}}{\isadigit{1}}{\isacharbraceright}{\kern0pt}\ \isaconst{lvnAr}\ \isaconst{lvnLv}\ {\isacharparenleft}{\kern0pt}\isaconst{lvgAnte}\ \isafree{Rv}\ {\isacharparenleft}{\kern0pt}\isaconst{lvgKU}\ \isafree{Rv}{\isacharparenright}{\kern0pt}\ {\isacharparenleft}{\kern0pt}\isaconst{lvgKH}\ \isafree{Rv}{\isacharparenright}{\kern0pt}{\isacharparenright}{\kern0pt}\ {\isacharparenleft}{\kern0pt}\isaconst{c{\isadigit{3}}xPhi}\ {\isacharparenleft}{\kern0pt}\isaconst{lvgS}\ \isafree{Rv}\ {\isacharparenleft}{\kern0pt}\isaconst{lvgKU}\ \isafree{Rv}{\isacharparenright}{\kern0pt}\ {\isacharparenleft}{\kern0pt}\isaconst{lvgKH}\ \isafree{Rv}{\isacharparenright}{\kern0pt}\ {\isacharparenleft}{\kern0pt}\isaconst{lift}\ {\isadigit{0}}\ {\isadigit{1}}{\isadigit{3}}\ \isavar{x}{\isacharparenright}{\kern0pt}\ {\isacharparenleft}{\kern0pt}\isaconst{lift}\ {\isadigit{0}}\ {\isadigit{1}}{\isadigit{6}}\ \isavar{x}{\isacharparenright}{\kern0pt}{\isacharparenright}{\kern0pt}{\isacharparenright}{\kern0pt}\ {\isacharparenleft}{\kern0pt}\isaconst{lvgS}\ \isafree{Rv}\ {\isacharparenleft}{\kern0pt}\isaconst{lvgKU}\ \isafree{Rv}{\isacharparenright}{\kern0pt}\ {\isacharparenleft}{\kern0pt}\isaconst{lvgKH}\ \isafree{Rv}{\isacharparenright}{\kern0pt}\ {\isacharparenleft}{\kern0pt}\isaconst{lift}\ {\isadigit{0}}\ {\isadigit{1}}{\isadigit{3}}\ \isavar{x}{\isacharparenright}{\kern0pt}\ {\isacharparenleft}{\kern0pt}\isaconst{lift}\ {\isadigit{0}}\ {\isadigit{1}}{\isadigit{6}}\ \isavar{x}{\isacharparenright}{\kern0pt}{\isacharparenright}{\kern0pt}}%
}%
\SNIP{SIGA-Paper-Statements:thm:lvo-Ttg-0}{%
\isakeywordONE{thm}\isamarkupfalse%
\ lvo{\isacharunderscore}{\kern0pt}Ttg%
\isanewline%
}%
\SNIP{SIGA-Paper-Statements:thm:lvo-Ttg-1}{%
\isa{\isaconst{trmGfix}\ {\isacharparenleft}{\kern0pt}\isaconst{c{\isadigit{3}}xPhi}\ {\isacharparenleft}{\kern0pt}\isaconst{lvgS}\ \isafree{Rv}\ \isavar{KU}\ \isavar{KH}\ {\isacharparenleft}{\kern0pt}\isaconst{lift}\ {\isadigit{0}}\ {\isadigit{1}}{\isadigit{3}}\ \isavar{x}{\isacharparenright}{\kern0pt}\ {\isacharparenleft}{\kern0pt}\isaconst{lift}\ {\isadigit{0}}\ {\isadigit{1}}{\isadigit{6}}\ \isavar{x}{\isacharparenright}{\kern0pt}{\isacharparenright}{\kern0pt}{\isacharparenright}{\kern0pt}\ {\isacharequal}{\kern0pt}\ \isaconst{lvgTO}\ \isafree{Rv}\ \isavar{KU}\ \isavar{KH}\ \isavar{x}}%
}%
\SNIP{SIGA-Paper-Statements:thm:tcs-synR-0}{%
\isakeywordONE{thm}\isamarkupfalse%
\ tcs{\isacharunderscore}{\kern0pt}synR%
\isanewline%
}%
\SNIP{SIGA-Paper-Statements:thm:tcs-synR-1}{%
\isa{\isaconst{kar{\isadigit{2}}}\ \isaconst{tc{\isadigit{0}}{\isacharunderscore}{\kern0pt}Phi{\isadigit{0}}}\isasep\isanewline
}%
\SNIP{SIGA-Paper-Statements:thm:tcs-synR-2}{%
\isaconst{fresh}\ {\isadigit{2}}\ \isaconst{tc{\isadigit{0}}{\isacharunderscore}{\kern0pt}Phi{\isadigit{0}}}\isasep\isanewline
}%
\SNIP{SIGA-Paper-Statements:thm:tcs-synR-3}{%
\isaconst{Syntax{\isacharunderscore}{\kern0pt}Term{\isachardot}{\kern0pt}closed}\ {\isacharparenleft}{\kern0pt}\isactrlbold {\isasymlambda}{\isacharparenleft}{\kern0pt}\isactrlbold {\isasymlambda}\isaconst{tc{\isadigit{0}}{\isacharunderscore}{\kern0pt}Phi{\isadigit{0}}}{\isacharparenright}{\kern0pt}{\isacharparenright}{\kern0pt}\isasep\isanewline
}%
\SNIP{SIGA-Paper-Statements:thm:tcs-synR-4}{%
\isaconst{kar{\isadigit{2}}}\ {\isacharparenleft}{\kern0pt}\isaconst{trmGfix}\ \isaconst{tc{\isadigit{0}}{\isacharunderscore}{\kern0pt}Phi{\isadigit{0}}}{\isacharparenright}{\kern0pt}}%
}%
\SNIP{SIGA-Paper-Statements:thm:tcs-cS-eq-0}{%
\isakeywordONE{thm}\isamarkupfalse%
\ tcs{\isacharunderscore}{\kern0pt}cS{\isacharunderscore}{\kern0pt}eq%
\isanewline%
}%
\SNIP{SIGA-Paper-Statements:thm:tcs-cS-eq-1}{%
\isa{\isavar{{\isasymGamma}}\ {\isasymturnstile}\ \isavar{y}\ \isactrlbold N\ {\isasymLongrightarrow}\ \isavar{{\isasymGamma}}\ {\isasymturnstile}\ \isaconst{bsubC}\ {\isacharparenleft}{\kern0pt}\isaconst{trNumC}\ \isavar{y}{\isacharparenright}{\kern0pt}\ \isaconst{tc{\isadigit{0}}{\isacharunderscore}{\kern0pt}cS}\ \isactrlbold {\isacharequal}{\kern0pt}\ \isaconst{mkAppS}\ {\isacharparenleft}{\kern0pt}\isactrlbold n{\isasymlbrace}\isaconst{trmGfix}\ \isaconst{tc{\isadigit{0}}{\isacharunderscore}{\kern0pt}Phi{\isadigit{0}}}{\isasymrbrace}{\isacharparenright}{\kern0pt}\ {\isacharparenleft}{\kern0pt}\isaconst{trNumC}\ \isavar{y}{\isacharparenright}{\kern0pt}}%
}%
\SNIP{SIGA-Paper-Statements:thm:tcs-cS-pt-0}{%
\isakeywordONE{thm}\isamarkupfalse%
\ tcs{\isacharunderscore}{\kern0pt}cS{\isacharunderscore}{\kern0pt}pt%
\isanewline%
}%
\SNIP{SIGA-Paper-Statements:thm:tcs-cS-pt-1}{%
\isa{\isavar{{\isasymGamma}}\ {\isasymturnstile}\ \isavar{y}\ \isactrlbold N\ {\isasymLongrightarrow}\ \isavar{{\isasymGamma}}\ {\isasymturnstile}\ \isaconst{tc{\isadigit{0}}{\isacharunderscore}{\kern0pt}W}\ \isaconst{tc{\isadigit{0}}{\isacharunderscore}{\kern0pt}cS}\ \isavar{y}\ \isactrlbold {\isacharequal}{\kern0pt}\ \isaconst{trP}\ \isactrlbold {\isadigit{0}}\ {\isacharparenleft}{\kern0pt}\isaconst{mkAppS}\ {\isacharparenleft}{\kern0pt}\isactrlbold n{\isasymlbrace}\isaconst{trmGfix}\ \isaconst{tc{\isadigit{0}}{\isacharunderscore}{\kern0pt}Phi{\isadigit{0}}}{\isasymrbrace}{\isacharparenright}{\kern0pt}\ {\isacharparenleft}{\kern0pt}\isaconst{trNumC}\ \isavar{y}{\isacharparenright}{\kern0pt}{\isacharparenright}{\kern0pt}\ {\isacharparenleft}{\kern0pt}\isactrlbold n\isaconst{Suc}\ {\isadigit{0}}{\isacharparenright}{\kern0pt}}%
}%
\SNIP{SIGA-Paper-Statements:context:lvg+11-0}{%
\isakeywordONE{context}\isamarkupfalse%
\ lvg%
}%
\SNIP{SIGA-Paper-Statements:thm:lvp-RIoAg-0}{%
\isakeywordONE{thm}\isamarkupfalse%
\ lvp{\isacharunderscore}{\kern0pt}RIoAg%
\isanewline%
}%
\SNIP{SIGA-Paper-Statements:thm:lvp-RIoAg-1}{%
\isa{{\isasymlbrakk}\isaconst{wft}\ \isavar{u}{\isacharsemicolon}{\kern0pt}\ \isaconst{wftx}\ {\isacharbraceleft}{\kern0pt}{\isadigit{1}}{\isadigit{0}}{\isacharcomma}{\kern0pt}\ {\isadigit{1}}{\isadigit{1}}{\isacharbraceright}{\kern0pt}\ \isavar{R}{\isacharsemicolon}{\kern0pt}\ \isaconst{wftx}\ {\isacharbraceleft}{\kern0pt}{\isadigit{1}}{\isadigit{0}}{\isacharcomma}{\kern0pt}\ {\isadigit{1}}{\isadigit{1}}{\isacharbraceright}{\kern0pt}\ \isavar{P}{\isacharsemicolon}{\kern0pt}\ \isaconst{wft}\ \isavar{C}{\isacharsemicolon}{\kern0pt}\ \isaconst{prf{\isacharunderscore}{\kern0pt}derives{\isachardot}{\kern0pt}entails}\ {\isacharparenleft}{\kern0pt}\isaconst{sri{\isacharunderscore}{\kern0pt}host{\isachardot}{\kern0pt}sri{\isacharunderscore}{\kern0pt}derives}\ {\isacharbraceleft}{\kern0pt}{\isadigit{1}}{\isadigit{0}}{\isacharcomma}{\kern0pt}\ {\isadigit{1}}{\isadigit{1}}{\isacharbraceright}{\kern0pt}\ \isaconst{lvnAr}\ {\isacharparenleft}{\kern0pt}\isaconst{lvgAnte}\ \isafree{Rv}\ {\isacharparenleft}{\kern0pt}\isaconst{lvgKU}\ \isafree{Rv}{\isacharparenright}{\kern0pt}\ {\isacharparenleft}{\kern0pt}\isaconst{lvgKH}\ \isafree{Rv}{\isacharparenright}{\kern0pt}{\isacharparenright}{\kern0pt}\ {\isacharparenleft}{\kern0pt}\isaconst{sri{\isacharunderscore}{\kern0pt}tab{\isachardot}{\kern0pt}sgf{\isacharunderscore}{\kern0pt}gfix}\ {\isacharbraceleft}{\kern0pt}{\isadigit{1}}{\isadigit{0}}{\isacharcomma}{\kern0pt}\ {\isadigit{1}}{\isadigit{1}}{\isacharbraceright}{\kern0pt}\ \isaconst{lvnAr}{\isacharparenright}{\kern0pt}\ {\isacharparenleft}{\kern0pt}{\isasymlambda}{\isacharunderscore}{\kern0pt}\ {\isacharunderscore}{\kern0pt}{\isachardot}{\kern0pt}\ {\isacharbrackleft}{\kern0pt}{\isacharbrackright}{\kern0pt}{\isacharparenright}{\kern0pt}{\isacharparenright}{\kern0pt}\ \isavar{{\isasymDelta}}\ {\isacharparenleft}{\kern0pt}\isavar{C}\ \isactrlbold N{\isacharparenright}{\kern0pt}{\isacharsemicolon}{\kern0pt}\ {\isasymAnd}\isabound{{\isasymTheta}}\ \isabound{v}{\isachardot}{\kern0pt}\ {\isasymlbrakk}\isaconst{wfcW}\ {\isacharparenleft}{\kern0pt}\isaconst{wftx}\ {\isacharbraceleft}{\kern0pt}{\isadigit{1}}{\isadigit{0}}{\isacharcomma}{\kern0pt}\ {\isadigit{1}}{\isadigit{1}}{\isacharbraceright}{\kern0pt}{\isacharparenright}{\kern0pt}\ \isabound{{\isasymTheta}}{\isacharsemicolon}{\kern0pt}\ {\isasymAnd}\isabound{{\isasymphi}}{\isachardot}{\kern0pt}\ \isaconst{prf{\isacharunderscore}{\kern0pt}derives{\isachardot}{\kern0pt}entails}\ {\isacharparenleft}{\kern0pt}\isaconst{sri{\isacharunderscore}{\kern0pt}host{\isachardot}{\kern0pt}sri{\isacharunderscore}{\kern0pt}derives}\ {\isacharbraceleft}{\kern0pt}{\isadigit{1}}{\isadigit{0}}{\isacharcomma}{\kern0pt}\ {\isadigit{1}}{\isadigit{1}}{\isacharbraceright}{\kern0pt}\ \isaconst{lvnAr}\ {\isacharparenleft}{\kern0pt}\isaconst{lvgAnte}\ \isafree{Rv}\ {\isacharparenleft}{\kern0pt}\isaconst{lvgKU}\ \isafree{Rv}{\isacharparenright}{\kern0pt}\ {\isacharparenleft}{\kern0pt}\isaconst{lvgKH}\ \isafree{Rv}{\isacharparenright}{\kern0pt}{\isacharparenright}{\kern0pt}\ {\isacharparenleft}{\kern0pt}\isaconst{sri{\isacharunderscore}{\kern0pt}tab{\isachardot}{\kern0pt}sgf{\isacharunderscore}{\kern0pt}gfix}\ {\isacharbraceleft}{\kern0pt}{\isadigit{1}}{\isadigit{0}}{\isacharcomma}{\kern0pt}\ {\isadigit{1}}{\isadigit{1}}{\isacharbraceright}{\kern0pt}\ \isaconst{lvnAr}{\isacharparenright}{\kern0pt}\ {\isacharparenleft}{\kern0pt}{\isasymlambda}{\isacharunderscore}{\kern0pt}\ {\isacharunderscore}{\kern0pt}{\isachardot}{\kern0pt}\ {\isacharbrackleft}{\kern0pt}{\isacharbrackright}{\kern0pt}{\isacharparenright}{\kern0pt}{\isacharparenright}{\kern0pt}\ \isavar{{\isasymDelta}}\ \isabound{{\isasymphi}}\ {\isasymLongrightarrow}\ \isaconst{prf{\isacharunderscore}{\kern0pt}derives{\isachardot}{\kern0pt}entails}\ {\isacharparenleft}{\kern0pt}\isaconst{sri{\isacharunderscore}{\kern0pt}host{\isachardot}{\kern0pt}sri{\isacharunderscore}{\kern0pt}derives}\ {\isacharbraceleft}{\kern0pt}{\isadigit{1}}{\isadigit{0}}{\isacharcomma}{\kern0pt}\ {\isadigit{1}}{\isadigit{1}}{\isacharbraceright}{\kern0pt}\ \isaconst{lvnAr}\ {\isacharparenleft}{\kern0pt}\isaconst{lvgAnte}\ \isafree{Rv}\ {\isacharparenleft}{\kern0pt}\isaconst{lvgKU}\ \isafree{Rv}{\isacharparenright}{\kern0pt}\ {\isacharparenleft}{\kern0pt}\isaconst{lvgKH}\ \isafree{Rv}{\isacharparenright}{\kern0pt}{\isacharparenright}{\kern0pt}\ {\isacharparenleft}{\kern0pt}\isaconst{sri{\isacharunderscore}{\kern0pt}tab{\isachardot}{\kern0pt}sgf{\isacharunderscore}{\kern0pt}gfix}\ {\isacharbraceleft}{\kern0pt}{\isadigit{1}}{\isadigit{0}}{\isacharcomma}{\kern0pt}\ {\isadigit{1}}{\isadigit{1}}{\isacharbraceright}{\kern0pt}\ \isaconst{lvnAr}{\isacharparenright}{\kern0pt}\ {\isacharparenleft}{\kern0pt}{\isasymlambda}{\isacharunderscore}{\kern0pt}\ {\isacharunderscore}{\kern0pt}{\isachardot}{\kern0pt}\ {\isacharbrackleft}{\kern0pt}{\isacharbrackright}{\kern0pt}{\isacharparenright}{\kern0pt}{\isacharparenright}{\kern0pt}\ \isabound{{\isasymTheta}}\ \isabound{{\isasymphi}}{\isacharsemicolon}{\kern0pt}\ \isaconst{prf{\isacharunderscore}{\kern0pt}derives{\isachardot}{\kern0pt}entails}\ {\isacharparenleft}{\kern0pt}\isaconst{sri{\isacharunderscore}{\kern0pt}host{\isachardot}{\kern0pt}sri{\isacharunderscore}{\kern0pt}derives}\ {\isacharbraceleft}{\kern0pt}{\isadigit{1}}{\isadigit{0}}{\isacharcomma}{\kern0pt}\ {\isadigit{1}}{\isadigit{1}}{\isacharbraceright}{\kern0pt}\ \isaconst{lvnAr}\ {\isacharparenleft}{\kern0pt}\isaconst{lvgAnte}\ \isafree{Rv}\ {\isacharparenleft}{\kern0pt}\isaconst{lvgKU}\ \isafree{Rv}{\isacharparenright}{\kern0pt}\ {\isacharparenleft}{\kern0pt}\isaconst{lvgKH}\ \isafree{Rv}{\isacharparenright}{\kern0pt}{\isacharparenright}{\kern0pt}\ {\isacharparenleft}{\kern0pt}\isaconst{sri{\isacharunderscore}{\kern0pt}tab{\isachardot}{\kern0pt}sgf{\isacharunderscore}{\kern0pt}gfix}\ {\isacharbraceleft}{\kern0pt}{\isadigit{1}}{\isadigit{0}}{\isacharcomma}{\kern0pt}\ {\isadigit{1}}{\isadigit{1}}{\isacharbraceright}{\kern0pt}\ \isaconst{lvnAr}{\isacharparenright}{\kern0pt}\ {\isacharparenleft}{\kern0pt}{\isasymlambda}{\isacharunderscore}{\kern0pt}\ {\isacharunderscore}{\kern0pt}{\isachardot}{\kern0pt}\ {\isacharbrackleft}{\kern0pt}{\isacharbrackright}{\kern0pt}{\isacharparenright}{\kern0pt}{\isacharparenright}{\kern0pt}\ \isabound{{\isasymTheta}}\ {\isacharparenleft}{\kern0pt}\isavar{P}\ \isactrlbold {\isasymcdot}\ \isabound{v}{\isacharparenright}{\kern0pt}{\isasymrbrakk}\ {\isasymLongrightarrow}\ \isaconst{prf{\isacharunderscore}{\kern0pt}derives{\isachardot}{\kern0pt}entails}\ {\isacharparenleft}{\kern0pt}\isaconst{sri{\isacharunderscore}{\kern0pt}host{\isachardot}{\kern0pt}sri{\isacharunderscore}{\kern0pt}derives}\ {\isacharbraceleft}{\kern0pt}{\isadigit{1}}{\isadigit{0}}{\isacharcomma}{\kern0pt}\ {\isadigit{1}}{\isadigit{1}}{\isacharbraceright}{\kern0pt}\ \isaconst{lvnAr}\ {\isacharparenleft}{\kern0pt}\isaconst{lvgAnte}\ \isafree{Rv}\ {\isacharparenleft}{\kern0pt}\isaconst{lvgKU}\ \isafree{Rv}{\isacharparenright}{\kern0pt}\ {\isacharparenleft}{\kern0pt}\isaconst{lvgKH}\ \isafree{Rv}{\isacharparenright}{\kern0pt}{\isacharparenright}{\kern0pt}\ {\isacharparenleft}{\kern0pt}\isaconst{sri{\isacharunderscore}{\kern0pt}tab{\isachardot}{\kern0pt}sgf{\isacharunderscore}{\kern0pt}gfix}\ {\isacharbraceleft}{\kern0pt}{\isadigit{1}}{\isadigit{0}}{\isacharcomma}{\kern0pt}\ {\isadigit{1}}{\isadigit{1}}{\isacharbraceright}{\kern0pt}\ \isaconst{lvnAr}{\isacharparenright}{\kern0pt}\ {\isacharparenleft}{\kern0pt}{\isasymlambda}{\isacharunderscore}{\kern0pt}\ {\isacharunderscore}{\kern0pt}{\isachardot}{\kern0pt}\ {\isacharbrackleft}{\kern0pt}{\isacharbrackright}{\kern0pt}{\isacharparenright}{\kern0pt}{\isacharparenright}{\kern0pt}\ \isabound{{\isasymTheta}}\ {\isacharparenleft}{\kern0pt}\isaconst{lvgTO}\ \isafree{Rv}\ {\isacharparenleft}{\kern0pt}\isaconst{lvgKU}\ \isafree{Rv}{\isacharparenright}{\kern0pt}\ {\isacharparenleft}{\kern0pt}\isaconst{lvgKH}\ \isafree{Rv}{\isacharparenright}{\kern0pt}\ \isavar{u}\ \isactrlbold {\isasymcdot}\ \isabound{v}{\isacharparenright}{\kern0pt}{\isacharsemicolon}{\kern0pt}\ {\isasymAnd}\isabound{{\isasymTheta}}\ \isabound{z}{\isachardot}{\kern0pt}\ {\isasymlbrakk}\isaconst{wfcW}\ {\isacharparenleft}{\kern0pt}\isaconst{wftx}\ {\isacharbraceleft}{\kern0pt}{\isadigit{1}}{\isadigit{0}}{\isacharcomma}{\kern0pt}\ {\isadigit{1}}{\isadigit{1}}{\isacharbraceright}{\kern0pt}{\isacharparenright}{\kern0pt}\ \isabound{{\isasymTheta}}{\isacharsemicolon}{\kern0pt}\ {\isasymAnd}\isabound{{\isasymphi}}{\isachardot}{\kern0pt}\ \isaconst{prf{\isacharunderscore}{\kern0pt}derives{\isachardot}{\kern0pt}entails}\ {\isacharparenleft}{\kern0pt}\isaconst{sri{\isacharunderscore}{\kern0pt}host{\isachardot}{\kern0pt}sri{\isacharunderscore}{\kern0pt}derives}\ {\isacharbraceleft}{\kern0pt}{\isadigit{1}}{\isadigit{0}}{\isacharcomma}{\kern0pt}\ {\isadigit{1}}{\isadigit{1}}{\isacharbraceright}{\kern0pt}\ \isaconst{lvnAr}\ {\isacharparenleft}{\kern0pt}\isaconst{lvgAnte}\ \isafree{Rv}\ {\isacharparenleft}{\kern0pt}\isaconst{lvgKU}\ \isafree{Rv}{\isacharparenright}{\kern0pt}\ {\isacharparenleft}{\kern0pt}\isaconst{lvgKH}\ \isafree{Rv}{\isacharparenright}{\kern0pt}{\isacharparenright}{\kern0pt}\ {\isacharparenleft}{\kern0pt}\isaconst{sri{\isacharunderscore}{\kern0pt}tab{\isachardot}{\kern0pt}sgf{\isacharunderscore}{\kern0pt}gfix}\ {\isacharbraceleft}{\kern0pt}{\isadigit{1}}{\isadigit{0}}{\isacharcomma}{\kern0pt}\ {\isadigit{1}}{\isadigit{1}}{\isacharbraceright}{\kern0pt}\ \isaconst{lvnAr}{\isacharparenright}{\kern0pt}\ {\isacharparenleft}{\kern0pt}{\isasymlambda}{\isacharunderscore}{\kern0pt}\ {\isacharunderscore}{\kern0pt}{\isachardot}{\kern0pt}\ {\isacharbrackleft}{\kern0pt}{\isacharbrackright}{\kern0pt}{\isacharparenright}{\kern0pt}{\isacharparenright}{\kern0pt}\ \isavar{{\isasymDelta}}\ \isabound{{\isasymphi}}\ {\isasymLongrightarrow}\ \isaconst{prf{\isacharunderscore}{\kern0pt}derives{\isachardot}{\kern0pt}entails}\ {\isacharparenleft}{\kern0pt}\isaconst{sri{\isacharunderscore}{\kern0pt}host{\isachardot}{\kern0pt}sri{\isacharunderscore}{\kern0pt}derives}\ {\isacharbraceleft}{\kern0pt}{\isadigit{1}}{\isadigit{0}}{\isacharcomma}{\kern0pt}\ {\isadigit{1}}{\isadigit{1}}{\isacharbraceright}{\kern0pt}\ \isaconst{lvnAr}\ {\isacharparenleft}{\kern0pt}\isaconst{lvgAnte}\ \isafree{Rv}\ {\isacharparenleft}{\kern0pt}\isaconst{lvgKU}\ \isafree{Rv}{\isacharparenright}{\kern0pt}\ {\isacharparenleft}{\kern0pt}\isaconst{lvgKH}\ \isafree{Rv}{\isacharparenright}{\kern0pt}{\isacharparenright}{\kern0pt}\ {\isacharparenleft}{\kern0pt}\isaconst{sri{\isacharunderscore}{\kern0pt}tab{\isachardot}{\kern0pt}sgf{\isacharunderscore}{\kern0pt}gfix}\ {\isacharbraceleft}{\kern0pt}{\isadigit{1}}{\isadigit{0}}{\isacharcomma}{\kern0pt}\ {\isadigit{1}}{\isadigit{1}}{\isacharbraceright}{\kern0pt}\ \isaconst{lvnAr}{\isacharparenright}{\kern0pt}\ {\isacharparenleft}{\kern0pt}{\isasymlambda}{\isacharunderscore}{\kern0pt}\ {\isacharunderscore}{\kern0pt}{\isachardot}{\kern0pt}\ {\isacharbrackleft}{\kern0pt}{\isacharbrackright}{\kern0pt}{\isacharparenright}{\kern0pt}{\isacharparenright}{\kern0pt}\ \isabound{{\isasymTheta}}\ \isabound{{\isasymphi}}{\isacharsemicolon}{\kern0pt}\ \isaconst{wft}\ \isabound{z}{\isacharsemicolon}{\kern0pt}\ \isaconst{prf{\isacharunderscore}{\kern0pt}derives{\isachardot}{\kern0pt}entails}\ {\isacharparenleft}{\kern0pt}\isaconst{sri{\isacharunderscore}{\kern0pt}host{\isachardot}{\kern0pt}sri{\isacharunderscore}{\kern0pt}derives}\ {\isacharbraceleft}{\kern0pt}{\isadigit{1}}{\isadigit{0}}{\isacharcomma}{\kern0pt}\ {\isadigit{1}}{\isadigit{1}}{\isacharbraceright}{\kern0pt}\ \isaconst{lvnAr}\ {\isacharparenleft}{\kern0pt}\isaconst{lvgAnte}\ \isafree{Rv}\ {\isacharparenleft}{\kern0pt}\isaconst{lvgKU}\ \isafree{Rv}{\isacharparenright}{\kern0pt}\ {\isacharparenleft}{\kern0pt}\isaconst{lvgKH}\ \isafree{Rv}{\isacharparenright}{\kern0pt}{\isacharparenright}{\kern0pt}\ {\isacharparenleft}{\kern0pt}\isaconst{sri{\isacharunderscore}{\kern0pt}tab{\isachardot}{\kern0pt}sgf{\isacharunderscore}{\kern0pt}gfix}\ {\isacharbraceleft}{\kern0pt}{\isadigit{1}}{\isadigit{0}}{\isacharcomma}{\kern0pt}\ {\isadigit{1}}{\isadigit{1}}{\isacharbraceright}{\kern0pt}\ \isaconst{lvnAr}{\isacharparenright}{\kern0pt}\ {\isacharparenleft}{\kern0pt}{\isasymlambda}{\isacharunderscore}{\kern0pt}\ {\isacharunderscore}{\kern0pt}{\isachardot}{\kern0pt}\ {\isacharbrackleft}{\kern0pt}{\isacharbrackright}{\kern0pt}{\isacharparenright}{\kern0pt}{\isacharparenright}{\kern0pt}\ \isabound{{\isasymTheta}}\ {\isacharparenleft}{\kern0pt}\isabound{z}\ \isactrlbold N{\isacharparenright}{\kern0pt}{\isacharsemicolon}{\kern0pt}\ \isaconst{prf{\isacharunderscore}{\kern0pt}derives{\isachardot}{\kern0pt}entails}\ {\isacharparenleft}{\kern0pt}\isaconst{sri{\isacharunderscore}{\kern0pt}host{\isachardot}{\kern0pt}sri{\isacharunderscore}{\kern0pt}derives}\ {\isacharbraceleft}{\kern0pt}{\isadigit{1}}{\isadigit{0}}{\isacharcomma}{\kern0pt}\ {\isadigit{1}}{\isadigit{1}}{\isacharbraceright}{\kern0pt}\ \isaconst{lvnAr}\ {\isacharparenleft}{\kern0pt}\isaconst{lvgAnte}\ \isafree{Rv}\ {\isacharparenleft}{\kern0pt}\isaconst{lvgKU}\ \isafree{Rv}{\isacharparenright}{\kern0pt}\ {\isacharparenleft}{\kern0pt}\isaconst{lvgKH}\ \isafree{Rv}{\isacharparenright}{\kern0pt}{\isacharparenright}{\kern0pt}\ {\isacharparenleft}{\kern0pt}\isaconst{sri{\isacharunderscore}{\kern0pt}tab{\isachardot}{\kern0pt}sgf{\isacharunderscore}{\kern0pt}gfix}\ {\isacharbraceleft}{\kern0pt}{\isadigit{1}}{\isadigit{0}}{\isacharcomma}{\kern0pt}\ {\isadigit{1}}{\isadigit{1}}{\isacharbraceright}{\kern0pt}\ \isaconst{lvnAr}{\isacharparenright}{\kern0pt}\ {\isacharparenleft}{\kern0pt}{\isasymlambda}{\isacharunderscore}{\kern0pt}\ {\isacharunderscore}{\kern0pt}{\isachardot}{\kern0pt}\ {\isacharbrackleft}{\kern0pt}{\isacharbrackright}{\kern0pt}{\isacharparenright}{\kern0pt}{\isacharparenright}{\kern0pt}\ \isabound{{\isasymTheta}}\ {\isacharparenleft}{\kern0pt}\isavar{P}\ \isactrlbold {\isasymcdot}\ \isaconst{trP}\ \isactrlbold {\isadigit{0}}\ {\isacharparenleft}{\kern0pt}\isaconst{mkAppS}\ \isavar{C}\ {\isacharparenleft}{\kern0pt}\isaconst{trNumC}\ \isabound{z}{\isacharparenright}{\kern0pt}{\isacharparenright}{\kern0pt}\ {\isacharparenleft}{\kern0pt}\isactrlbold n\isaconst{Suc}\ {\isadigit{0}}{\isacharparenright}{\kern0pt}{\isacharparenright}{\kern0pt}{\isasymrbrakk}\ {\isasymLongrightarrow}\ \isaconst{prf{\isacharunderscore}{\kern0pt}derives{\isachardot}{\kern0pt}entails}\ {\isacharparenleft}{\kern0pt}\isaconst{sri{\isacharunderscore}{\kern0pt}host{\isachardot}{\kern0pt}sri{\isacharunderscore}{\kern0pt}derives}\ {\isacharbraceleft}{\kern0pt}{\isadigit{1}}{\isadigit{0}}{\isacharcomma}{\kern0pt}\ {\isadigit{1}}{\isadigit{1}}{\isacharbraceright}{\kern0pt}\ \isaconst{lvnAr}\ {\isacharparenleft}{\kern0pt}\isaconst{lvgAnte}\ \isafree{Rv}\ {\isacharparenleft}{\kern0pt}\isaconst{lvgKU}\ \isafree{Rv}{\isacharparenright}{\kern0pt}\ {\isacharparenleft}{\kern0pt}\isaconst{lvgKH}\ \isafree{Rv}{\isacharparenright}{\kern0pt}{\isacharparenright}{\kern0pt}\ {\isacharparenleft}{\kern0pt}\isaconst{sri{\isacharunderscore}{\kern0pt}tab{\isachardot}{\kern0pt}sgf{\isacharunderscore}{\kern0pt}gfix}\ {\isacharbraceleft}{\kern0pt}{\isadigit{1}}{\isadigit{0}}{\isacharcomma}{\kern0pt}\ {\isadigit{1}}{\isadigit{1}}{\isacharbraceright}{\kern0pt}\ \isaconst{lvnAr}{\isacharparenright}{\kern0pt}\ {\isacharparenleft}{\kern0pt}{\isasymlambda}{\isacharunderscore}{\kern0pt}\ {\isacharunderscore}{\kern0pt}{\isachardot}{\kern0pt}\ {\isacharbrackleft}{\kern0pt}{\isacharbrackright}{\kern0pt}{\isacharparenright}{\kern0pt}{\isacharparenright}{\kern0pt}\ \isabound{{\isasymTheta}}\ {\isacharparenleft}{\kern0pt}\isavar{R}\ \isactrlbold {\isasymcdot}\ \isabound{z}{\isacharparenright}{\kern0pt}{\isacharsemicolon}{\kern0pt}\ {\isasymAnd}\isabound{{\isasymTheta}}\ \isabound{v}{\isachardot}{\kern0pt}\ {\isasymlbrakk}\isaconst{wfcW}\ {\isacharparenleft}{\kern0pt}\isaconst{wftx}\ {\isacharbraceleft}{\kern0pt}{\isadigit{1}}{\isadigit{0}}{\isacharcomma}{\kern0pt}\ {\isadigit{1}}{\isadigit{1}}{\isacharbraceright}{\kern0pt}{\isacharparenright}{\kern0pt}\ \isabound{{\isasymTheta}}{\isacharsemicolon}{\kern0pt}\ {\isasymAnd}\isabound{{\isasymphi}}{\isachardot}{\kern0pt}\ \isaconst{prf{\isacharunderscore}{\kern0pt}derives{\isachardot}{\kern0pt}entails}\ {\isacharparenleft}{\kern0pt}\isaconst{sri{\isacharunderscore}{\kern0pt}host{\isachardot}{\kern0pt}sri{\isacharunderscore}{\kern0pt}derives}\ {\isacharbraceleft}{\kern0pt}{\isadigit{1}}{\isadigit{0}}{\isacharcomma}{\kern0pt}\ {\isadigit{1}}{\isadigit{1}}{\isacharbraceright}{\kern0pt}\ \isaconst{lvnAr}\ {\isacharparenleft}{\kern0pt}\isaconst{lvgAnte}\ \isafree{Rv}\ {\isacharparenleft}{\kern0pt}\isaconst{lvgKU}\ \isafree{Rv}{\isacharparenright}{\kern0pt}\ {\isacharparenleft}{\kern0pt}\isaconst{lvgKH}\ \isafree{Rv}{\isacharparenright}{\kern0pt}{\isacharparenright}{\kern0pt}\ {\isacharparenleft}{\kern0pt}\isaconst{sri{\isacharunderscore}{\kern0pt}tab{\isachardot}{\kern0pt}sgf{\isacharunderscore}{\kern0pt}gfix}\ {\isacharbraceleft}{\kern0pt}{\isadigit{1}}{\isadigit{0}}{\isacharcomma}{\kern0pt}\ {\isadigit{1}}{\isadigit{1}}{\isacharbraceright}{\kern0pt}\ \isaconst{lvnAr}{\isacharparenright}{\kern0pt}\ {\isacharparenleft}{\kern0pt}{\isasymlambda}{\isacharunderscore}{\kern0pt}\ {\isacharunderscore}{\kern0pt}{\isachardot}{\kern0pt}\ {\isacharbrackleft}{\kern0pt}{\isacharbrackright}{\kern0pt}{\isacharparenright}{\kern0pt}{\isacharparenright}{\kern0pt}\ \isavar{{\isasymDelta}}\ \isabound{{\isasymphi}}\ {\isasymLongrightarrow}\ \isaconst{prf{\isacharunderscore}{\kern0pt}derives{\isachardot}{\kern0pt}entails}\ {\isacharparenleft}{\kern0pt}\isaconst{sri{\isacharunderscore}{\kern0pt}host{\isachardot}{\kern0pt}sri{\isacharunderscore}{\kern0pt}derives}\ {\isacharbraceleft}{\kern0pt}{\isadigit{1}}{\isadigit{0}}{\isacharcomma}{\kern0pt}\ {\isadigit{1}}{\isadigit{1}}{\isacharbraceright}{\kern0pt}\ \isaconst{lvnAr}\ {\isacharparenleft}{\kern0pt}\isaconst{lvgAnte}\ \isafree{Rv}\ {\isacharparenleft}{\kern0pt}\isaconst{lvgKU}\ \isafree{Rv}{\isacharparenright}{\kern0pt}\ {\isacharparenleft}{\kern0pt}\isaconst{lvgKH}\ \isafree{Rv}{\isacharparenright}{\kern0pt}{\isacharparenright}{\kern0pt}\ {\isacharparenleft}{\kern0pt}\isaconst{sri{\isacharunderscore}{\kern0pt}tab{\isachardot}{\kern0pt}sgf{\isacharunderscore}{\kern0pt}gfix}\ {\isacharbraceleft}{\kern0pt}{\isadigit{1}}{\isadigit{0}}{\isacharcomma}{\kern0pt}\ {\isadigit{1}}{\isadigit{1}}{\isacharbraceright}{\kern0pt}\ \isaconst{lvnAr}{\isacharparenright}{\kern0pt}\ {\isacharparenleft}{\kern0pt}{\isasymlambda}{\isacharunderscore}{\kern0pt}\ {\isacharunderscore}{\kern0pt}{\isachardot}{\kern0pt}\ {\isacharbrackleft}{\kern0pt}{\isacharbrackright}{\kern0pt}{\isacharparenright}{\kern0pt}{\isacharparenright}{\kern0pt}\ \isabound{{\isasymTheta}}\ \isabound{{\isasymphi}}{\isacharsemicolon}{\kern0pt}\ \isaconst{wft}\ \isabound{v}{\isacharsemicolon}{\kern0pt}\ \isaconst{prf{\isacharunderscore}{\kern0pt}derives{\isachardot}{\kern0pt}entails}\ {\isacharparenleft}{\kern0pt}\isaconst{sri{\isacharunderscore}{\kern0pt}host{\isachardot}{\kern0pt}sri{\isacharunderscore}{\kern0pt}derives}\ {\isacharbraceleft}{\kern0pt}{\isadigit{1}}{\isadigit{0}}{\isacharcomma}{\kern0pt}\ {\isadigit{1}}{\isadigit{1}}{\isacharbraceright}{\kern0pt}\ \isaconst{lvnAr}\ {\isacharparenleft}{\kern0pt}\isaconst{lvgAnte}\ \isafree{Rv}\ {\isacharparenleft}{\kern0pt}\isaconst{lvgKU}\ \isafree{Rv}{\isacharparenright}{\kern0pt}\ {\isacharparenleft}{\kern0pt}\isaconst{lvgKH}\ \isafree{Rv}{\isacharparenright}{\kern0pt}{\isacharparenright}{\kern0pt}\ {\isacharparenleft}{\kern0pt}\isaconst{sri{\isacharunderscore}{\kern0pt}tab{\isachardot}{\kern0pt}sgf{\isacharunderscore}{\kern0pt}gfix}\ {\isacharbraceleft}{\kern0pt}{\isadigit{1}}{\isadigit{0}}{\isacharcomma}{\kern0pt}\ {\isadigit{1}}{\isadigit{1}}{\isacharbraceright}{\kern0pt}\ \isaconst{lvnAr}{\isacharparenright}{\kern0pt}\ {\isacharparenleft}{\kern0pt}{\isasymlambda}{\isacharunderscore}{\kern0pt}\ {\isacharunderscore}{\kern0pt}{\isachardot}{\kern0pt}\ {\isacharbrackleft}{\kern0pt}{\isacharbrackright}{\kern0pt}{\isacharparenright}{\kern0pt}{\isacharparenright}{\kern0pt}\ \isabound{{\isasymTheta}}\ {\isacharparenleft}{\kern0pt}\isabound{v}\ \isactrlbold N{\isacharparenright}{\kern0pt}{\isacharsemicolon}{\kern0pt}\ \isaconst{prf{\isacharunderscore}{\kern0pt}derives{\isachardot}{\kern0pt}entails}\ {\isacharparenleft}{\kern0pt}\isaconst{sri{\isacharunderscore}{\kern0pt}host{\isachardot}{\kern0pt}sri{\isacharunderscore}{\kern0pt}derives}\ {\isacharbraceleft}{\kern0pt}{\isadigit{1}}{\isadigit{0}}{\isacharcomma}{\kern0pt}\ {\isadigit{1}}{\isadigit{1}}{\isacharbraceright}{\kern0pt}\ \isaconst{lvnAr}\ {\isacharparenleft}{\kern0pt}\isaconst{lvgAnte}\ \isafree{Rv}\ {\isacharparenleft}{\kern0pt}\isaconst{lvgKU}\ \isafree{Rv}{\isacharparenright}{\kern0pt}\ {\isacharparenleft}{\kern0pt}\isaconst{lvgKH}\ \isafree{Rv}{\isacharparenright}{\kern0pt}{\isacharparenright}{\kern0pt}\ {\isacharparenleft}{\kern0pt}\isaconst{sri{\isacharunderscore}{\kern0pt}tab{\isachardot}{\kern0pt}sgf{\isacharunderscore}{\kern0pt}gfix}\ {\isacharbraceleft}{\kern0pt}{\isadigit{1}}{\isadigit{0}}{\isacharcomma}{\kern0pt}\ {\isadigit{1}}{\isadigit{1}}{\isacharbraceright}{\kern0pt}\ \isaconst{lvnAr}{\isacharparenright}{\kern0pt}\ {\isacharparenleft}{\kern0pt}{\isasymlambda}{\isacharunderscore}{\kern0pt}\ {\isacharunderscore}{\kern0pt}{\isachardot}{\kern0pt}\ {\isacharbrackleft}{\kern0pt}{\isacharbrackright}{\kern0pt}{\isacharparenright}{\kern0pt}{\isacharparenright}{\kern0pt}\ \isabound{{\isasymTheta}}\ {\isacharparenleft}{\kern0pt}\isafree{Rv}\ \isactrlbold {\isasymcdot}\ \isabound{v}\ \isactrlbold {\isasymcdot}\ \isavar{u}{\isacharparenright}{\kern0pt}{\isasymrbrakk}\ {\isasymLongrightarrow}\ \isaconst{prf{\isacharunderscore}{\kern0pt}derives{\isachardot}{\kern0pt}entails}\ {\isacharparenleft}{\kern0pt}\isaconst{sri{\isacharunderscore}{\kern0pt}host{\isachardot}{\kern0pt}sri{\isacharunderscore}{\kern0pt}derives}\ {\isacharbraceleft}{\kern0pt}{\isadigit{1}}{\isadigit{0}}{\isacharcomma}{\kern0pt}\ {\isadigit{1}}{\isadigit{1}}{\isacharbraceright}{\kern0pt}\ \isaconst{lvnAr}\ {\isacharparenleft}{\kern0pt}\isaconst{lvgAnte}\ \isafree{Rv}\ {\isacharparenleft}{\kern0pt}\isaconst{lvgKU}\ \isafree{Rv}{\isacharparenright}{\kern0pt}\ {\isacharparenleft}{\kern0pt}\isaconst{lvgKH}\ \isafree{Rv}{\isacharparenright}{\kern0pt}{\isacharparenright}{\kern0pt}\ {\isacharparenleft}{\kern0pt}\isaconst{sri{\isacharunderscore}{\kern0pt}tab{\isachardot}{\kern0pt}sgf{\isacharunderscore}{\kern0pt}gfix}\ {\isacharbraceleft}{\kern0pt}{\isadigit{1}}{\isadigit{0}}{\isacharcomma}{\kern0pt}\ {\isadigit{1}}{\isadigit{1}}{\isacharbraceright}{\kern0pt}\ \isaconst{lvnAr}{\isacharparenright}{\kern0pt}\ {\isacharparenleft}{\kern0pt}{\isasymlambda}{\isacharunderscore}{\kern0pt}\ {\isacharunderscore}{\kern0pt}{\isachardot}{\kern0pt}\ {\isacharbrackleft}{\kern0pt}{\isacharbrackright}{\kern0pt}{\isacharparenright}{\kern0pt}{\isacharparenright}{\kern0pt}\ \isabound{{\isasymTheta}}\ {\isacharparenleft}{\kern0pt}\isaconst{bsub}\ \isabound{v}\ {\isacharparenleft}{\kern0pt}\isaconst{lvw{\isacharunderscore}{\kern0pt}Mg}\ \isafree{Rv}{\isacharparenright}{\kern0pt}{\isacharparenright}{\kern0pt}{\isacharsemicolon}{\kern0pt}\ \isaconst{wfcW}\ {\isacharparenleft}{\kern0pt}\isaconst{wftx}\ {\isacharbraceleft}{\kern0pt}{\isadigit{1}}{\isadigit{0}}{\isacharcomma}{\kern0pt}\ {\isadigit{1}}{\isadigit{1}}{\isacharbraceright}{\kern0pt}{\isacharparenright}{\kern0pt}\ \isavar{{\isasymDelta}}{\isacharsemicolon}{\kern0pt}\ \isaconst{wft}\ \isavar{w}{\isacharsemicolon}{\kern0pt}\ \isaconst{wft}\ \isavar{x}{\isacharsemicolon}{\kern0pt}\ \isaconst{wft}\ \isavar{y}{\isacharsemicolon}{\kern0pt}\ \isaconst{prf{\isacharunderscore}{\kern0pt}derives{\isachardot}{\kern0pt}entails}\ {\isacharparenleft}{\kern0pt}\isaconst{sri{\isacharunderscore}{\kern0pt}host{\isachardot}{\kern0pt}sri{\isacharunderscore}{\kern0pt}derives}\ {\isacharbraceleft}{\kern0pt}{\isadigit{1}}{\isadigit{0}}{\isacharcomma}{\kern0pt}\ {\isadigit{1}}{\isadigit{1}}{\isacharbraceright}{\kern0pt}\ \isaconst{lvnAr}\ {\isacharparenleft}{\kern0pt}\isaconst{lvgAnte}\ \isafree{Rv}\ {\isacharparenleft}{\kern0pt}\isaconst{lvgKU}\ \isafree{Rv}{\isacharparenright}{\kern0pt}\ {\isacharparenleft}{\kern0pt}\isaconst{lvgKH}\ \isafree{Rv}{\isacharparenright}{\kern0pt}{\isacharparenright}{\kern0pt}\ {\isacharparenleft}{\kern0pt}\isaconst{sri{\isacharunderscore}{\kern0pt}tab{\isachardot}{\kern0pt}sgf{\isacharunderscore}{\kern0pt}gfix}\ {\isacharbraceleft}{\kern0pt}{\isadigit{1}}{\isadigit{0}}{\isacharcomma}{\kern0pt}\ {\isadigit{1}}{\isadigit{1}}{\isacharbraceright}{\kern0pt}\ \isaconst{lvnAr}{\isacharparenright}{\kern0pt}\ {\isacharparenleft}{\kern0pt}{\isasymlambda}{\isacharunderscore}{\kern0pt}\ {\isacharunderscore}{\kern0pt}{\isachardot}{\kern0pt}\ {\isacharbrackleft}{\kern0pt}{\isacharbrackright}{\kern0pt}{\isacharparenright}{\kern0pt}{\isacharparenright}{\kern0pt}\ \isavar{{\isasymDelta}}\ {\isacharparenleft}{\kern0pt}\isavar{w}\ \isactrlbold N{\isacharparenright}{\kern0pt}{\isacharsemicolon}{\kern0pt}\ \isaconst{prf{\isacharunderscore}{\kern0pt}derives{\isachardot}{\kern0pt}entails}\ {\isacharparenleft}{\kern0pt}\isaconst{sri{\isacharunderscore}{\kern0pt}host{\isachardot}{\kern0pt}sri{\isacharunderscore}{\kern0pt}derives}\ {\isacharbraceleft}{\kern0pt}{\isadigit{1}}{\isadigit{0}}{\isacharcomma}{\kern0pt}\ {\isadigit{1}}{\isadigit{1}}{\isacharbraceright}{\kern0pt}\ \isaconst{lvnAr}\ {\isacharparenleft}{\kern0pt}\isaconst{lvgAnte}\ \isafree{Rv}\ {\isacharparenleft}{\kern0pt}\isaconst{lvgKU}\ \isafree{Rv}{\isacharparenright}{\kern0pt}\ {\isacharparenleft}{\kern0pt}\isaconst{lvgKH}\ \isafree{Rv}{\isacharparenright}{\kern0pt}{\isacharparenright}{\kern0pt}\ {\isacharparenleft}{\kern0pt}\isaconst{sri{\isacharunderscore}{\kern0pt}tab{\isachardot}{\kern0pt}sgf{\isacharunderscore}{\kern0pt}gfix}\ {\isacharbraceleft}{\kern0pt}{\isadigit{1}}{\isadigit{0}}{\isacharcomma}{\kern0pt}\ {\isadigit{1}}{\isadigit{1}}{\isacharbraceright}{\kern0pt}\ \isaconst{lvnAr}{\isacharparenright}{\kern0pt}\ {\isacharparenleft}{\kern0pt}{\isasymlambda}{\isacharunderscore}{\kern0pt}\ {\isacharunderscore}{\kern0pt}{\isachardot}{\kern0pt}\ {\isacharbrackleft}{\kern0pt}{\isacharbrackright}{\kern0pt}{\isacharparenright}{\kern0pt}{\isacharparenright}{\kern0pt}\ \isavar{{\isasymDelta}}\ {\isacharparenleft}{\kern0pt}\isavar{x}\ \isactrlbold N{\isacharparenright}{\kern0pt}{\isacharsemicolon}{\kern0pt}\ \isaconst{prf{\isacharunderscore}{\kern0pt}derives{\isachardot}{\kern0pt}entails}\ {\isacharparenleft}{\kern0pt}\isaconst{sri{\isacharunderscore}{\kern0pt}host{\isachardot}{\kern0pt}sri{\isacharunderscore}{\kern0pt}derives}\ {\isacharbraceleft}{\kern0pt}{\isadigit{1}}{\isadigit{0}}{\isacharcomma}{\kern0pt}\ {\isadigit{1}}{\isadigit{1}}{\isacharbraceright}{\kern0pt}\ \isaconst{lvnAr}\ {\isacharparenleft}{\kern0pt}\isaconst{lvgAnte}\ \isafree{Rv}\ {\isacharparenleft}{\kern0pt}\isaconst{lvgKU}\ \isafree{Rv}{\isacharparenright}{\kern0pt}\ {\isacharparenleft}{\kern0pt}\isaconst{lvgKH}\ \isafree{Rv}{\isacharparenright}{\kern0pt}{\isacharparenright}{\kern0pt}\ {\isacharparenleft}{\kern0pt}\isaconst{sri{\isacharunderscore}{\kern0pt}tab{\isachardot}{\kern0pt}sgf{\isacharunderscore}{\kern0pt}gfix}\ {\isacharbraceleft}{\kern0pt}{\isadigit{1}}{\isadigit{0}}{\isacharcomma}{\kern0pt}\ {\isadigit{1}}{\isadigit{1}}{\isacharbraceright}{\kern0pt}\ \isaconst{lvnAr}{\isacharparenright}{\kern0pt}\ {\isacharparenleft}{\kern0pt}{\isasymlambda}{\isacharunderscore}{\kern0pt}\ {\isacharunderscore}{\kern0pt}{\isachardot}{\kern0pt}\ {\isacharbrackleft}{\kern0pt}{\isacharbrackright}{\kern0pt}{\isacharparenright}{\kern0pt}{\isacharparenright}{\kern0pt}\ \isavar{{\isasymDelta}}\ {\isacharparenleft}{\kern0pt}\isavar{y}\ \isactrlbold N{\isacharparenright}{\kern0pt}{\isacharsemicolon}{\kern0pt}\ \isaconst{prf{\isacharunderscore}{\kern0pt}derives{\isachardot}{\kern0pt}entails}\ {\isacharparenleft}{\kern0pt}\isaconst{sri{\isacharunderscore}{\kern0pt}host{\isachardot}{\kern0pt}sri{\isacharunderscore}{\kern0pt}derives}\ {\isacharbraceleft}{\kern0pt}{\isadigit{1}}{\isadigit{0}}{\isacharcomma}{\kern0pt}\ {\isadigit{1}}{\isadigit{1}}{\isacharbraceright}{\kern0pt}\ \isaconst{lvnAr}\ {\isacharparenleft}{\kern0pt}\isaconst{lvgAnte}\ \isafree{Rv}\ {\isacharparenleft}{\kern0pt}\isaconst{lvgKU}\ \isafree{Rv}{\isacharparenright}{\kern0pt}\ {\isacharparenleft}{\kern0pt}\isaconst{lvgKH}\ \isafree{Rv}{\isacharparenright}{\kern0pt}{\isacharparenright}{\kern0pt}\ {\isacharparenleft}{\kern0pt}\isaconst{sri{\isacharunderscore}{\kern0pt}tab{\isachardot}{\kern0pt}sgf{\isacharunderscore}{\kern0pt}gfix}\ {\isacharbraceleft}{\kern0pt}{\isadigit{1}}{\isadigit{0}}{\isacharcomma}{\kern0pt}\ {\isadigit{1}}{\isadigit{1}}{\isacharbraceright}{\kern0pt}\ \isaconst{lvnAr}{\isacharparenright}{\kern0pt}\ {\isacharparenleft}{\kern0pt}{\isasymlambda}{\isacharunderscore}{\kern0pt}\ {\isacharunderscore}{\kern0pt}{\isachardot}{\kern0pt}\ {\isacharbrackleft}{\kern0pt}{\isacharbrackright}{\kern0pt}{\isacharparenright}{\kern0pt}{\isacharparenright}{\kern0pt}\ \isavar{{\isasymDelta}}\ {\isacharparenleft}{\kern0pt}\isaconst{trEnvP}\ \isavar{P}\ {\isacharparenleft}{\kern0pt}\isaconst{trP}\ \isactrlbold {\isadigit{0}}\ {\isacharparenleft}{\kern0pt}\isaconst{lvpRcO}\ \isavar{C}\ \isavar{w}\ \isavar{x}\ \isavar{y}{\isacharparenright}{\kern0pt}\ {\isacharparenleft}{\kern0pt}\isactrlbold n\isaconst{Suc}\ {\isadigit{0}}{\isacharparenright}{\kern0pt}{\isacharparenright}{\kern0pt}\ {\isasymdownharpoonleft}\ \isaconst{disjL}\ {\isacharparenleft}{\kern0pt}\isaconst{trClauses}\ {\isacharat}{\kern0pt}\ \isaconst{c{\isadigit{3}}xExt}\ {\isacharparenleft}{\kern0pt}\isaconst{lvgS}\ \isafree{Rv}\ {\isacharparenleft}{\kern0pt}\isaconst{lvgKU}\ \isafree{Rv}{\isacharparenright}{\kern0pt}\ {\isacharparenleft}{\kern0pt}\isaconst{lvgKH}\ \isafree{Rv}{\isacharparenright}{\kern0pt}\ {\isacharparenleft}{\kern0pt}\isaconst{lift}\ {\isadigit{0}}\ {\isadigit{1}}{\isadigit{3}}\ \isavar{u}{\isacharparenright}{\kern0pt}\ {\isacharparenleft}{\kern0pt}\isaconst{lift}\ {\isadigit{0}}\ {\isadigit{1}}{\isadigit{6}}\ \isavar{u}{\isacharparenright}{\kern0pt}{\isacharparenright}{\kern0pt}{\isacharparenright}{\kern0pt}{\isacharparenright}{\kern0pt}{\isasymrbrakk}\ {\isasymLongrightarrow}\ \isaconst{prf{\isacharunderscore}{\kern0pt}derives{\isachardot}{\kern0pt}entails}\ {\isacharparenleft}{\kern0pt}\isaconst{sri{\isacharunderscore}{\kern0pt}host{\isachardot}{\kern0pt}sri{\isacharunderscore}{\kern0pt}derives}\ {\isacharbraceleft}{\kern0pt}{\isadigit{1}}{\isadigit{0}}{\isacharcomma}{\kern0pt}\ {\isadigit{1}}{\isadigit{1}}{\isacharbraceright}{\kern0pt}\ \isaconst{lvnAr}\ {\isacharparenleft}{\kern0pt}\isaconst{lvgAnte}\ \isafree{Rv}\ {\isacharparenleft}{\kern0pt}\isaconst{lvgKU}\ \isafree{Rv}{\isacharparenright}{\kern0pt}\ {\isacharparenleft}{\kern0pt}\isaconst{lvgKH}\ \isafree{Rv}{\isacharparenright}{\kern0pt}{\isacharparenright}{\kern0pt}\ {\isacharparenleft}{\kern0pt}\isaconst{sri{\isacharunderscore}{\kern0pt}tab{\isachardot}{\kern0pt}sgf{\isacharunderscore}{\kern0pt}gfix}\ {\isacharbraceleft}{\kern0pt}{\isadigit{1}}{\isadigit{0}}{\isacharcomma}{\kern0pt}\ {\isadigit{1}}{\isadigit{1}}{\isacharbraceright}{\kern0pt}\ \isaconst{lvnAr}{\isacharparenright}{\kern0pt}\ {\isacharparenleft}{\kern0pt}{\isasymlambda}{\isacharunderscore}{\kern0pt}\ {\isacharunderscore}{\kern0pt}{\isachardot}{\kern0pt}\ {\isacharbrackleft}{\kern0pt}{\isacharbrackright}{\kern0pt}{\isacharparenright}{\kern0pt}{\isacharparenright}{\kern0pt}\ \isavar{{\isasymDelta}}\ {\isacharparenleft}{\kern0pt}\isaconst{c{\isadigit{3}}xF}\ {\isadigit{1}}{\isadigit{0}}\ {\isacharbrackleft}{\kern0pt}\isavar{w}{\isacharcomma}{\kern0pt}\ \isavar{x}{\isacharbrackright}{\kern0pt}\ {\isacharparenleft}{\kern0pt}\isavar{R}\ \isactrlbold {\isasymcdot}\ \isavar{y}{\isacharparenright}{\kern0pt}{\isacharparenright}{\kern0pt}}%
}%
\SNIP{SIGA-Paper-Statements:context:sri-tab-re+9-0}{%
\isakeywordONE{context}\isamarkupfalse%
\ sri{\isacharunderscore}{\kern0pt}tab{\isacharunderscore}{\kern0pt}re%
}%
\SNIP{SIGA-Paper-Statements:thm:hgt-ix-ex-0}{%
\isakeywordONE{thm}\isamarkupfalse%
\ hgt{\isacharunderscore}{\kern0pt}ix{\isacharunderscore}{\kern0pt}ex%
\isanewline%
}%
\SNIP{SIGA-Paper-Statements:thm:hgt-ix-ex-1}{%
\isa{{\isasymexists}\isabound{Mi}\ \isabound{Ar}\ \isabound{Tm}{\isachardot}{\kern0pt}\ \isaconst{c{\isadigit{3}}x{\isacharunderscore}{\kern0pt}ix}\ \isafree{slt}\ \isafree{sR}\ \isafree{E}\ \isafree{ar}\ \isafree{lv}\ \isafree{ante}\ \isabound{Mi}\ \isabound{Ar}\ \isabound{Tm}}%
}%
\SNIP{SIGA-Paper-Statements:context:sri-tab-rev+4-0}{%
\isakeywordONE{context}\isamarkupfalse%
\ sri{\isacharunderscore}{\kern0pt}tab{\isacharunderscore}{\kern0pt}rev%
}%
\SNIP{SIGA-Paper-Statements:thm:hgt-goedel2-ix-0}{%
\isakeywordONE{thm}\isamarkupfalse%
\ hgt{\isacharunderscore}{\kern0pt}goedel{\isadigit{2}}{\isacharunderscore}{\kern0pt}ix%
\isanewline%
}%
\SNIP{SIGA-Paper-Statements:thm:hgt-goedel2-ix-1}{%
\isa{\isaconst{c{\isadigit{3}}x{\isacharunderscore}{\kern0pt}ix}\ \isafree{slt}\ \isafree{sR}\ \isafree{E}\ \isafree{ar}\ \isafree{lv}\ \isafree{ante}\ \isavar{Mi}\ \isavar{Ar}\ \isavar{Tm}\ {\isasymLongrightarrow}\ {\isasymnot}\ \isaconst{prf{\isacharunderscore}{\kern0pt}derives{\isachardot}{\kern0pt}entails}\ {\isacharparenleft}{\kern0pt}\isaconst{sri{\isacharunderscore}{\kern0pt}host{\isachardot}{\kern0pt}sri{\isacharunderscore}{\kern0pt}derives}\ \isafree{E}\ \isafree{ar}\ \isafree{ante}\ \isaconst{sgf{\isacharunderscore}{\kern0pt}gfix}\ {\isacharparenleft}{\kern0pt}{\isasymlambda}{\isacharunderscore}{\kern0pt}\ {\isacharunderscore}{\kern0pt}{\isachardot}{\kern0pt}\ {\isacharbrackleft}{\kern0pt}{\isacharbrackright}{\kern0pt}{\isacharparenright}{\kern0pt}{\isacharparenright}{\kern0pt}\ {\isasymemptyset}\ {\isacharparenleft}{\kern0pt}\isactrlbold A\ \isactrlbold {\isasymcdot}\ {\isacharparenleft}{\kern0pt}\isactrlbold {\isasymlambda}{\isacharparenleft}{\kern0pt}\isactrlbold {\isasymnot}\isaconst{iChkD}\ {\isacharparenleft}{\kern0pt}\isaconst{drvChkIdxG}\ {\isacharparenleft}{\kern0pt}\isaconst{hostL}\ \isavar{Mi}\ \isavar{Ar}\ \isavar{Tm}\ {\isacharparenleft}{\kern0pt}\isaconst{hostLx}\ \isavar{Mi}\ {\isacharparenleft}{\kern0pt}\isaconst{chkGfixXIdx}\ {\isacharparenleft}{\kern0pt}\isaconst{miG}\ \isavar{Mi}{\isacharparenright}{\kern0pt}\ \isavar{Ar}\ {\isacharparenleft}{\kern0pt}\isaconst{wftXdIdx}\ {\isacharparenleft}{\kern0pt}\isaconst{miG}\ \isavar{Mi}{\isacharparenright}{\kern0pt}{\isacharparenright}{\kern0pt}{\isacharparenright}{\kern0pt}{\isacharparenright}{\kern0pt}{\isacharparenright}{\kern0pt}{\isacharparenright}{\kern0pt}\ \isactrlbold v\isactrlsub {\isadigit{0}}\ \isaconst{cEq{\isadigit{0}}{\isadigit{1}}}{\isacharparenright}{\kern0pt}{\isacharparenright}{\kern0pt}{\isacharparenright}{\kern0pt}\ {\isasymand}\ {\isacharparenleft}{\kern0pt}{\isasymforall}\isabound{P}\ \isabound{c}{\isachardot}{\kern0pt}\ {\isacharparenleft}{\kern0pt}{\isasymemptyset}\ {\isasymturnstile}\ \isaconst{iChkD}\ {\isacharparenleft}{\kern0pt}\isaconst{drvChkIdxG}\ {\isacharparenleft}{\kern0pt}\isaconst{hostL}\ \isavar{Mi}\ \isavar{Ar}\ \isavar{Tm}\ {\isacharparenleft}{\kern0pt}\isaconst{hostLx}\ \isavar{Mi}\ {\isacharparenleft}{\kern0pt}\isaconst{chkGfixXIdx}\ {\isacharparenleft}{\kern0pt}\isaconst{miG}\ \isavar{Mi}{\isacharparenright}{\kern0pt}\ \isavar{Ar}\ {\isacharparenleft}{\kern0pt}\isaconst{wftXdIdx}\ {\isacharparenleft}{\kern0pt}\isaconst{miG}\ \isavar{Mi}{\isacharparenright}{\kern0pt}{\isacharparenright}{\kern0pt}{\isacharparenright}{\kern0pt}{\isacharparenright}{\kern0pt}{\isacharparenright}{\kern0pt}{\isacharparenright}{\kern0pt}\ {\isacharparenleft}{\kern0pt}\isactrlbold n{\isasymlbrace}\isabound{P}{\isasymrbrace}{\isacharparenright}{\kern0pt}\ {\isacharparenleft}{\kern0pt}\isactrlbold n{\isasymlbrace}\isabound{c}{\isasymrbrace}{\isacharparenright}{\kern0pt}{\isacharparenright}{\kern0pt}\ {\isacharequal}{\kern0pt}\ \isaconst{prf{\isacharunderscore}{\kern0pt}derives{\isachardot}{\kern0pt}proves}\ {\isacharparenleft}{\kern0pt}\isaconst{sri{\isacharunderscore}{\kern0pt}host{\isachardot}{\kern0pt}sri{\isacharunderscore}{\kern0pt}derives}\ \isafree{E}\ \isafree{ar}\ \isafree{ante}\ \isaconst{sgf{\isacharunderscore}{\kern0pt}gfix}\ {\isacharparenleft}{\kern0pt}{\isasymlambda}{\isacharunderscore}{\kern0pt}\ {\isacharunderscore}{\kern0pt}{\isachardot}{\kern0pt}\ {\isacharbrackleft}{\kern0pt}{\isacharbrackright}{\kern0pt}{\isacharparenright}{\kern0pt}{\isacharparenright}{\kern0pt}\ \isabound{P}\ {\isasymemptyset}\ \isabound{c}{\isacharparenright}{\kern0pt}}%
}%
\SNIP{SIGA-Paper-Statements:thm:hgt-goedel2-tab-0}{%
\isakeywordONE{thm}\isamarkupfalse%
\ hgt{\isacharunderscore}{\kern0pt}goedel{\isadigit{2}}{\isacharunderscore}{\kern0pt}tab%
\isanewline%
}%
\SNIP{SIGA-Paper-Statements:thm:hgt-goedel2-tab-1}{%
\isa{{\isasymexists}\isabound{Mi}\ \isabound{Ar}\ \isabound{Tm}{\isachardot}{\kern0pt}\ \isaconst{c{\isadigit{3}}x{\isacharunderscore}{\kern0pt}ix}\ \isafree{slt}\ \isafree{sR}\ \isafree{E}\ \isafree{ar}\ \isafree{lv}\ \isafree{ante}\ \isabound{Mi}\ \isabound{Ar}\ \isabound{Tm}\ {\isasymand}\ {\isasymnot}\ \isaconst{prf{\isacharunderscore}{\kern0pt}derives{\isachardot}{\kern0pt}entails}\ {\isacharparenleft}{\kern0pt}\isaconst{sri{\isacharunderscore}{\kern0pt}host{\isachardot}{\kern0pt}sri{\isacharunderscore}{\kern0pt}derives}\ \isafree{E}\ \isafree{ar}\ \isafree{ante}\ \isaconst{sgf{\isacharunderscore}{\kern0pt}gfix}\ {\isacharparenleft}{\kern0pt}{\isasymlambda}{\isacharunderscore}{\kern0pt}\ {\isacharunderscore}{\kern0pt}{\isachardot}{\kern0pt}\ {\isacharbrackleft}{\kern0pt}{\isacharbrackright}{\kern0pt}{\isacharparenright}{\kern0pt}{\isacharparenright}{\kern0pt}\ {\isasymemptyset}\ {\isacharparenleft}{\kern0pt}\isactrlbold A\ \isactrlbold {\isasymcdot}\ {\isacharparenleft}{\kern0pt}\isactrlbold {\isasymlambda}{\isacharparenleft}{\kern0pt}\isactrlbold {\isasymnot}\isaconst{iChkD}\ {\isacharparenleft}{\kern0pt}\isaconst{drvChkIdxG}\ {\isacharparenleft}{\kern0pt}\isaconst{hostL}\ \isabound{Mi}\ \isabound{Ar}\ \isabound{Tm}\ {\isacharparenleft}{\kern0pt}\isaconst{hostLx}\ \isabound{Mi}\ {\isacharparenleft}{\kern0pt}\isaconst{chkGfixXIdx}\ {\isacharparenleft}{\kern0pt}\isaconst{miG}\ \isabound{Mi}{\isacharparenright}{\kern0pt}\ \isabound{Ar}\ {\isacharparenleft}{\kern0pt}\isaconst{wftXdIdx}\ {\isacharparenleft}{\kern0pt}\isaconst{miG}\ \isabound{Mi}{\isacharparenright}{\kern0pt}{\isacharparenright}{\kern0pt}{\isacharparenright}{\kern0pt}{\isacharparenright}{\kern0pt}{\isacharparenright}{\kern0pt}{\isacharparenright}{\kern0pt}\ \isactrlbold v\isactrlsub {\isadigit{0}}\ \isaconst{cEq{\isadigit{0}}{\isadigit{1}}}{\isacharparenright}{\kern0pt}{\isacharparenright}{\kern0pt}{\isacharparenright}{\kern0pt}\ {\isasymand}\ {\isacharparenleft}{\kern0pt}{\isasymforall}\isabound{P}\ \isabound{c}{\isachardot}{\kern0pt}\ {\isacharparenleft}{\kern0pt}{\isasymemptyset}\ {\isasymturnstile}\ \isaconst{iChkD}\ {\isacharparenleft}{\kern0pt}\isaconst{drvChkIdxG}\ {\isacharparenleft}{\kern0pt}\isaconst{hostL}\ \isabound{Mi}\ \isabound{Ar}\ \isabound{Tm}\ {\isacharparenleft}{\kern0pt}\isaconst{hostLx}\ \isabound{Mi}\ {\isacharparenleft}{\kern0pt}\isaconst{chkGfixXIdx}\ {\isacharparenleft}{\kern0pt}\isaconst{miG}\ \isabound{Mi}{\isacharparenright}{\kern0pt}\ \isabound{Ar}\ {\isacharparenleft}{\kern0pt}\isaconst{wftXdIdx}\ {\isacharparenleft}{\kern0pt}\isaconst{miG}\ \isabound{Mi}{\isacharparenright}{\kern0pt}{\isacharparenright}{\kern0pt}{\isacharparenright}{\kern0pt}{\isacharparenright}{\kern0pt}{\isacharparenright}{\kern0pt}{\isacharparenright}{\kern0pt}\ {\isacharparenleft}{\kern0pt}\isactrlbold n{\isasymlbrace}\isabound{P}{\isasymrbrace}{\isacharparenright}{\kern0pt}\ {\isacharparenleft}{\kern0pt}\isactrlbold n{\isasymlbrace}\isabound{c}{\isasymrbrace}{\isacharparenright}{\kern0pt}{\isacharparenright}{\kern0pt}\ {\isacharequal}{\kern0pt}\ \isaconst{prf{\isacharunderscore}{\kern0pt}derives{\isachardot}{\kern0pt}proves}\ {\isacharparenleft}{\kern0pt}\isaconst{sri{\isacharunderscore}{\kern0pt}host{\isachardot}{\kern0pt}sri{\isacharunderscore}{\kern0pt}derives}\ \isafree{E}\ \isafree{ar}\ \isafree{ante}\ \isaconst{sgf{\isacharunderscore}{\kern0pt}gfix}\ {\isacharparenleft}{\kern0pt}{\isasymlambda}{\isacharunderscore}{\kern0pt}\ {\isacharunderscore}{\kern0pt}{\isachardot}{\kern0pt}\ {\isacharbrackleft}{\kern0pt}{\isacharbrackright}{\kern0pt}{\isacharparenright}{\kern0pt}{\isacharparenright}{\kern0pt}\ \isabound{P}\ {\isasymemptyset}\ \isabound{c}{\isacharparenright}{\kern0pt}}%
}%
\SNIP{SIGA-Paper-Statements:context:rga+78-0}{%
\isakeywordONE{context}\isamarkupfalse%
\ rga%
}%
\SNIP{SIGA-Paper-Statements:thm:hgt-rku-goedel2-0}{%
\isakeywordONE{thm}\isamarkupfalse%
\ hgt{\isacharunderscore}{\kern0pt}rku{\isacharunderscore}{\kern0pt}goedel{\isadigit{2}}%
\isanewline%
}%
\SNIP{SIGA-Paper-Statements:thm:hgt-rku-goedel2-1}{%
\isa{{\isasymexists}\isabound{Mi}\ \isabound{Ar}\ \isabound{Tm}{\isachardot}{\kern0pt}\ \isaconst{c{\isadigit{3}}x{\isacharunderscore}{\kern0pt}ix}\ \isaconst{sri{\isacharunderscore}{\kern0pt}nlt}\ \isaconst{sri{\isacharunderscore}{\kern0pt}nR}\ \isaconst{rku{\isacharunderscore}{\kern0pt}E}\ \isaconst{rku{\isacharunderscore}{\kern0pt}ar}\ \isaconst{rku{\isacharunderscore}{\kern0pt}lv}\ \isaconst{rku{\isacharunderscore}{\kern0pt}ante}\ \isabound{Mi}\ \isabound{Ar}\ \isabound{Tm}\ {\isasymand}\ {\isasymnot}\ \isaconst{prf{\isacharunderscore}{\kern0pt}derives{\isachardot}{\kern0pt}entails}\ {\isacharparenleft}{\kern0pt}\isaconst{sri{\isacharunderscore}{\kern0pt}host{\isachardot}{\kern0pt}sri{\isacharunderscore}{\kern0pt}derives}\ \isaconst{rku{\isacharunderscore}{\kern0pt}E}\ \isaconst{rku{\isacharunderscore}{\kern0pt}ar}\ \isaconst{rku{\isacharunderscore}{\kern0pt}ante}\ {\isacharparenleft}{\kern0pt}\isaconst{sri{\isacharunderscore}{\kern0pt}tab{\isachardot}{\kern0pt}sgf{\isacharunderscore}{\kern0pt}gfix}\ \isaconst{rku{\isacharunderscore}{\kern0pt}E}\ \isaconst{rku{\isacharunderscore}{\kern0pt}ar}{\isacharparenright}{\kern0pt}\ {\isacharparenleft}{\kern0pt}{\isasymlambda}{\isacharunderscore}{\kern0pt}\ {\isacharunderscore}{\kern0pt}{\isachardot}{\kern0pt}\ {\isacharbrackleft}{\kern0pt}{\isacharbrackright}{\kern0pt}{\isacharparenright}{\kern0pt}{\isacharparenright}{\kern0pt}\ {\isasymemptyset}\ {\isacharparenleft}{\kern0pt}\isactrlbold A\ \isactrlbold {\isasymcdot}\ {\isacharparenleft}{\kern0pt}\isactrlbold {\isasymlambda}{\isacharparenleft}{\kern0pt}\isactrlbold {\isasymnot}\isaconst{iChkD}\ {\isacharparenleft}{\kern0pt}\isaconst{drvChkIdxG}\ {\isacharparenleft}{\kern0pt}\isaconst{hostL}\ \isabound{Mi}\ \isabound{Ar}\ \isabound{Tm}\ {\isacharparenleft}{\kern0pt}\isaconst{hostLx}\ \isabound{Mi}\ {\isacharparenleft}{\kern0pt}\isaconst{chkGfixXIdx}\ {\isacharparenleft}{\kern0pt}\isaconst{miG}\ \isabound{Mi}{\isacharparenright}{\kern0pt}\ \isabound{Ar}\ {\isacharparenleft}{\kern0pt}\isaconst{wftXdIdx}\ {\isacharparenleft}{\kern0pt}\isaconst{miG}\ \isabound{Mi}{\isacharparenright}{\kern0pt}{\isacharparenright}{\kern0pt}{\isacharparenright}{\kern0pt}{\isacharparenright}{\kern0pt}{\isacharparenright}{\kern0pt}{\isacharparenright}{\kern0pt}\ \isactrlbold v\isactrlsub {\isadigit{0}}\ \isaconst{cEq{\isadigit{0}}{\isadigit{1}}}{\isacharparenright}{\kern0pt}{\isacharparenright}{\kern0pt}{\isacharparenright}{\kern0pt}\ {\isasymand}\ {\isacharparenleft}{\kern0pt}{\isasymforall}\isabound{P}\ \isabound{c}{\isachardot}{\kern0pt}\ {\isacharparenleft}{\kern0pt}{\isasymemptyset}\ {\isasymturnstile}\ \isaconst{iChkD}\ {\isacharparenleft}{\kern0pt}\isaconst{drvChkIdxG}\ {\isacharparenleft}{\kern0pt}\isaconst{hostL}\ \isabound{Mi}\ \isabound{Ar}\ \isabound{Tm}\ {\isacharparenleft}{\kern0pt}\isaconst{hostLx}\ \isabound{Mi}\ {\isacharparenleft}{\kern0pt}\isaconst{chkGfixXIdx}\ {\isacharparenleft}{\kern0pt}\isaconst{miG}\ \isabound{Mi}{\isacharparenright}{\kern0pt}\ \isabound{Ar}\ {\isacharparenleft}{\kern0pt}\isaconst{wftXdIdx}\ {\isacharparenleft}{\kern0pt}\isaconst{miG}\ \isabound{Mi}{\isacharparenright}{\kern0pt}{\isacharparenright}{\kern0pt}{\isacharparenright}{\kern0pt}{\isacharparenright}{\kern0pt}{\isacharparenright}{\kern0pt}{\isacharparenright}{\kern0pt}\ {\isacharparenleft}{\kern0pt}\isactrlbold n{\isasymlbrace}\isabound{P}{\isasymrbrace}{\isacharparenright}{\kern0pt}\ {\isacharparenleft}{\kern0pt}\isactrlbold n{\isasymlbrace}\isabound{c}{\isasymrbrace}{\isacharparenright}{\kern0pt}{\isacharparenright}{\kern0pt}\ {\isacharequal}{\kern0pt}\ \isaconst{prf{\isacharunderscore}{\kern0pt}derives{\isachardot}{\kern0pt}proves}\ {\isacharparenleft}{\kern0pt}\isaconst{sri{\isacharunderscore}{\kern0pt}host{\isachardot}{\kern0pt}sri{\isacharunderscore}{\kern0pt}derives}\ \isaconst{rku{\isacharunderscore}{\kern0pt}E}\ \isaconst{rku{\isacharunderscore}{\kern0pt}ar}\ \isaconst{rku{\isacharunderscore}{\kern0pt}ante}\ {\isacharparenleft}{\kern0pt}\isaconst{sri{\isacharunderscore}{\kern0pt}tab{\isachardot}{\kern0pt}sgf{\isacharunderscore}{\kern0pt}gfix}\ \isaconst{rku{\isacharunderscore}{\kern0pt}E}\ \isaconst{rku{\isacharunderscore}{\kern0pt}ar}{\isacharparenright}{\kern0pt}\ {\isacharparenleft}{\kern0pt}{\isasymlambda}{\isacharunderscore}{\kern0pt}\ {\isacharunderscore}{\kern0pt}{\isachardot}{\kern0pt}\ {\isacharbrackleft}{\kern0pt}{\isacharbrackright}{\kern0pt}{\isacharparenright}{\kern0pt}{\isacharparenright}{\kern0pt}\ \isabound{P}\ {\isasymemptyset}\ \isabound{c}{\isacharparenright}{\kern0pt}}%
}%
\SNIP{SIGA-Paper-Statements:thm:hgt-P0-goedel2-0}{%
\isakeywordONE{thm}\isamarkupfalse%
\ hgt{\isacharunderscore}{\kern0pt}P{\isadigit{0}}{\isacharunderscore}{\kern0pt}goedel{\isadigit{2}}%
\isanewline%
}%
\SNIP{SIGA-Paper-Statements:thm:hgt-P0-goedel2-1}{%
\isa{{\isasymexists}\isabound{Mi}\ \isabound{Ar}\ \isabound{Tm}{\isachardot}{\kern0pt}\ \isaconst{c{\isadigit{3}}x{\isacharunderscore}{\kern0pt}ix}\ {\isacharparenleft}{\kern0pt}\isaconst{fst}\ \isaconst{sc{\isacharunderscore}{\kern0pt}P{\isadigit{0}}}{\isacharparenright}{\kern0pt}\ {\isacharparenleft}{\kern0pt}\isaconst{snd}\ \isaconst{sc{\isacharunderscore}{\kern0pt}P{\isadigit{0}}}{\isacharparenright}{\kern0pt}\ \isaconst{sc{\isacharunderscore}{\kern0pt}E}\ \isaconst{sc{\isacharunderscore}{\kern0pt}ar}\ \isaconst{sc{\isacharunderscore}{\kern0pt}rk}\ {\isacharparenleft}{\kern0pt}\isaconst{sc{\isacharunderscore}{\kern0pt}ante}\ \isaconst{sc{\isacharunderscore}{\kern0pt}A{\isadigit{0}}}\ {\isacharparenleft}{\kern0pt}\isaconst{snd}\ \isaconst{sc{\isacharunderscore}{\kern0pt}P{\isadigit{0}}}{\isacharparenright}{\kern0pt}{\isacharparenright}{\kern0pt}\ \isabound{Mi}\ \isabound{Ar}\ \isabound{Tm}\ {\isasymand}\ {\isasymnot}\ \isaconst{prf{\isacharunderscore}{\kern0pt}derives{\isachardot}{\kern0pt}entails}\ {\isacharparenleft}{\kern0pt}\isaconst{sri{\isacharunderscore}{\kern0pt}host{\isachardot}{\kern0pt}sri{\isacharunderscore}{\kern0pt}derives}\ \isaconst{sc{\isacharunderscore}{\kern0pt}E}\ \isaconst{sc{\isacharunderscore}{\kern0pt}ar}\ {\isacharparenleft}{\kern0pt}\isaconst{sc{\isacharunderscore}{\kern0pt}ante}\ \isaconst{sc{\isacharunderscore}{\kern0pt}A{\isadigit{0}}}\ {\isacharparenleft}{\kern0pt}\isaconst{snd}\ \isaconst{sc{\isacharunderscore}{\kern0pt}P{\isadigit{0}}}{\isacharparenright}{\kern0pt}{\isacharparenright}{\kern0pt}\ {\isacharparenleft}{\kern0pt}\isaconst{sri{\isacharunderscore}{\kern0pt}tab{\isachardot}{\kern0pt}sgf{\isacharunderscore}{\kern0pt}gfix}\ \isaconst{sc{\isacharunderscore}{\kern0pt}E}\ \isaconst{sc{\isacharunderscore}{\kern0pt}ar}{\isacharparenright}{\kern0pt}\ {\isacharparenleft}{\kern0pt}{\isasymlambda}{\isacharunderscore}{\kern0pt}\ {\isacharunderscore}{\kern0pt}{\isachardot}{\kern0pt}\ {\isacharbrackleft}{\kern0pt}{\isacharbrackright}{\kern0pt}{\isacharparenright}{\kern0pt}{\isacharparenright}{\kern0pt}\ {\isasymemptyset}\ {\isacharparenleft}{\kern0pt}\isactrlbold A\ \isactrlbold {\isasymcdot}\ {\isacharparenleft}{\kern0pt}\isactrlbold {\isasymlambda}{\isacharparenleft}{\kern0pt}\isactrlbold {\isasymnot}\isaconst{iChkD}\ {\isacharparenleft}{\kern0pt}\isaconst{drvChkIdxG}\ {\isacharparenleft}{\kern0pt}\isaconst{hostL}\ \isabound{Mi}\ \isabound{Ar}\ \isabound{Tm}\ {\isacharparenleft}{\kern0pt}\isaconst{hostLx}\ \isabound{Mi}\ {\isacharparenleft}{\kern0pt}\isaconst{chkGfixXIdx}\ {\isacharparenleft}{\kern0pt}\isaconst{miG}\ \isabound{Mi}{\isacharparenright}{\kern0pt}\ \isabound{Ar}\ {\isacharparenleft}{\kern0pt}\isaconst{wftXdIdx}\ {\isacharparenleft}{\kern0pt}\isaconst{miG}\ \isabound{Mi}{\isacharparenright}{\kern0pt}{\isacharparenright}{\kern0pt}{\isacharparenright}{\kern0pt}{\isacharparenright}{\kern0pt}{\isacharparenright}{\kern0pt}{\isacharparenright}{\kern0pt}\ \isactrlbold v\isactrlsub {\isadigit{0}}\ \isaconst{cEq{\isadigit{0}}{\isadigit{1}}}{\isacharparenright}{\kern0pt}{\isacharparenright}{\kern0pt}{\isacharparenright}{\kern0pt}\ {\isasymand}\ {\isacharparenleft}{\kern0pt}{\isasymforall}\isabound{P}\ \isabound{c}{\isachardot}{\kern0pt}\ {\isacharparenleft}{\kern0pt}{\isasymemptyset}\ {\isasymturnstile}\ \isaconst{iChkD}\ {\isacharparenleft}{\kern0pt}\isaconst{drvChkIdxG}\ {\isacharparenleft}{\kern0pt}\isaconst{hostL}\ \isabound{Mi}\ \isabound{Ar}\ \isabound{Tm}\ {\isacharparenleft}{\kern0pt}\isaconst{hostLx}\ \isabound{Mi}\ {\isacharparenleft}{\kern0pt}\isaconst{chkGfixXIdx}\ {\isacharparenleft}{\kern0pt}\isaconst{miG}\ \isabound{Mi}{\isacharparenright}{\kern0pt}\ \isabound{Ar}\ {\isacharparenleft}{\kern0pt}\isaconst{wftXdIdx}\ {\isacharparenleft}{\kern0pt}\isaconst{miG}\ \isabound{Mi}{\isacharparenright}{\kern0pt}{\isacharparenright}{\kern0pt}{\isacharparenright}{\kern0pt}{\isacharparenright}{\kern0pt}{\isacharparenright}{\kern0pt}{\isacharparenright}{\kern0pt}\ {\isacharparenleft}{\kern0pt}\isactrlbold n{\isasymlbrace}\isabound{P}{\isasymrbrace}{\isacharparenright}{\kern0pt}\ {\isacharparenleft}{\kern0pt}\isactrlbold n{\isasymlbrace}\isabound{c}{\isasymrbrace}{\isacharparenright}{\kern0pt}{\isacharparenright}{\kern0pt}\ {\isacharequal}{\kern0pt}\ \isaconst{prf{\isacharunderscore}{\kern0pt}derives{\isachardot}{\kern0pt}proves}\ {\isacharparenleft}{\kern0pt}\isaconst{sri{\isacharunderscore}{\kern0pt}host{\isachardot}{\kern0pt}sri{\isacharunderscore}{\kern0pt}derives}\ \isaconst{sc{\isacharunderscore}{\kern0pt}E}\ \isaconst{sc{\isacharunderscore}{\kern0pt}ar}\ {\isacharparenleft}{\kern0pt}\isaconst{sc{\isacharunderscore}{\kern0pt}ante}\ \isaconst{sc{\isacharunderscore}{\kern0pt}A{\isadigit{0}}}\ {\isacharparenleft}{\kern0pt}\isaconst{snd}\ \isaconst{sc{\isacharunderscore}{\kern0pt}P{\isadigit{0}}}{\isacharparenright}{\kern0pt}{\isacharparenright}{\kern0pt}\ {\isacharparenleft}{\kern0pt}\isaconst{sri{\isacharunderscore}{\kern0pt}tab{\isachardot}{\kern0pt}sgf{\isacharunderscore}{\kern0pt}gfix}\ \isaconst{sc{\isacharunderscore}{\kern0pt}E}\ \isaconst{sc{\isacharunderscore}{\kern0pt}ar}{\isacharparenright}{\kern0pt}\ {\isacharparenleft}{\kern0pt}{\isasymlambda}{\isacharunderscore}{\kern0pt}\ {\isacharunderscore}{\kern0pt}{\isachardot}{\kern0pt}\ {\isacharbrackleft}{\kern0pt}{\isacharbrackright}{\kern0pt}{\isacharparenright}{\kern0pt}{\isacharparenright}{\kern0pt}\ \isabound{P}\ {\isasymemptyset}\ \isabound{c}{\isacharparenright}{\kern0pt}}%
}%
\SNIP{SIGA-Paper-Statements:thm:hgt-Q-goedel2-0}{%
\isakeywordONE{thm}\isamarkupfalse%
\ hgt{\isacharunderscore}{\kern0pt}Q{\isacharunderscore}{\kern0pt}goedel{\isadigit{2}}%
\isanewline%
}%
\SNIP{SIGA-Paper-Statements:thm:hgt-Q-goedel2-1}{%
\isa{{\isasymexists}\isabound{Mi}\ \isabound{Ar}\ \isabound{Tm}{\isachardot}{\kern0pt}\ \isaconst{c{\isadigit{3}}x{\isacharunderscore}{\kern0pt}ix}\ \isaconst{sc{\isacharunderscore}{\kern0pt}ltQ}\ \isaconst{sc{\isacharunderscore}{\kern0pt}RQ}\ \isaconst{sc{\isacharunderscore}{\kern0pt}E}\ \isaconst{sc{\isacharunderscore}{\kern0pt}ar}\ \isaconst{sc{\isacharunderscore}{\kern0pt}rk}\ {\isacharparenleft}{\kern0pt}\isaconst{sc{\isacharunderscore}{\kern0pt}ante}\ \isaconst{sc{\isacharunderscore}{\kern0pt}AQ}\ \isaconst{sc{\isacharunderscore}{\kern0pt}RQ}{\isacharparenright}{\kern0pt}\ \isabound{Mi}\ \isabound{Ar}\ \isabound{Tm}\ {\isasymand}\ {\isasymnot}\ \isaconst{prf{\isacharunderscore}{\kern0pt}derives{\isachardot}{\kern0pt}entails}\ {\isacharparenleft}{\kern0pt}\isaconst{sri{\isacharunderscore}{\kern0pt}host{\isachardot}{\kern0pt}sri{\isacharunderscore}{\kern0pt}derives}\ \isaconst{sc{\isacharunderscore}{\kern0pt}E}\ \isaconst{sc{\isacharunderscore}{\kern0pt}ar}\ {\isacharparenleft}{\kern0pt}\isaconst{sc{\isacharunderscore}{\kern0pt}ante}\ \isaconst{sc{\isacharunderscore}{\kern0pt}AQ}\ \isaconst{sc{\isacharunderscore}{\kern0pt}RQ}{\isacharparenright}{\kern0pt}\ {\isacharparenleft}{\kern0pt}\isaconst{sri{\isacharunderscore}{\kern0pt}tab{\isachardot}{\kern0pt}sgf{\isacharunderscore}{\kern0pt}gfix}\ \isaconst{sc{\isacharunderscore}{\kern0pt}E}\ \isaconst{sc{\isacharunderscore}{\kern0pt}ar}{\isacharparenright}{\kern0pt}\ {\isacharparenleft}{\kern0pt}{\isasymlambda}{\isacharunderscore}{\kern0pt}\ {\isacharunderscore}{\kern0pt}{\isachardot}{\kern0pt}\ {\isacharbrackleft}{\kern0pt}{\isacharbrackright}{\kern0pt}{\isacharparenright}{\kern0pt}{\isacharparenright}{\kern0pt}\ {\isasymemptyset}\ {\isacharparenleft}{\kern0pt}\isactrlbold A\ \isactrlbold {\isasymcdot}\ {\isacharparenleft}{\kern0pt}\isactrlbold {\isasymlambda}{\isacharparenleft}{\kern0pt}\isactrlbold {\isasymnot}\isaconst{iChkD}\ {\isacharparenleft}{\kern0pt}\isaconst{drvChkIdxG}\ {\isacharparenleft}{\kern0pt}\isaconst{hostL}\ \isabound{Mi}\ \isabound{Ar}\ \isabound{Tm}\ {\isacharparenleft}{\kern0pt}\isaconst{hostLx}\ \isabound{Mi}\ {\isacharparenleft}{\kern0pt}\isaconst{chkGfixXIdx}\ {\isacharparenleft}{\kern0pt}\isaconst{miG}\ \isabound{Mi}{\isacharparenright}{\kern0pt}\ \isabound{Ar}\ {\isacharparenleft}{\kern0pt}\isaconst{wftXdIdx}\ {\isacharparenleft}{\kern0pt}\isaconst{miG}\ \isabound{Mi}{\isacharparenright}{\kern0pt}{\isacharparenright}{\kern0pt}{\isacharparenright}{\kern0pt}{\isacharparenright}{\kern0pt}{\isacharparenright}{\kern0pt}{\isacharparenright}{\kern0pt}\ \isactrlbold v\isactrlsub {\isadigit{0}}\ \isaconst{cEq{\isadigit{0}}{\isadigit{1}}}{\isacharparenright}{\kern0pt}{\isacharparenright}{\kern0pt}{\isacharparenright}{\kern0pt}\ {\isasymand}\ {\isacharparenleft}{\kern0pt}{\isasymforall}\isabound{P}\ \isabound{c}{\isachardot}{\kern0pt}\ {\isacharparenleft}{\kern0pt}{\isasymemptyset}\ {\isasymturnstile}\ \isaconst{iChkD}\ {\isacharparenleft}{\kern0pt}\isaconst{drvChkIdxG}\ {\isacharparenleft}{\kern0pt}\isaconst{hostL}\ \isabound{Mi}\ \isabound{Ar}\ \isabound{Tm}\ {\isacharparenleft}{\kern0pt}\isaconst{hostLx}\ \isabound{Mi}\ {\isacharparenleft}{\kern0pt}\isaconst{chkGfixXIdx}\ {\isacharparenleft}{\kern0pt}\isaconst{miG}\ \isabound{Mi}{\isacharparenright}{\kern0pt}\ \isabound{Ar}\ {\isacharparenleft}{\kern0pt}\isaconst{wftXdIdx}\ {\isacharparenleft}{\kern0pt}\isaconst{miG}\ \isabound{Mi}{\isacharparenright}{\kern0pt}{\isacharparenright}{\kern0pt}{\isacharparenright}{\kern0pt}{\isacharparenright}{\kern0pt}{\isacharparenright}{\kern0pt}{\isacharparenright}{\kern0pt}\ {\isacharparenleft}{\kern0pt}\isactrlbold n{\isasymlbrace}\isabound{P}{\isasymrbrace}{\isacharparenright}{\kern0pt}\ {\isacharparenleft}{\kern0pt}\isactrlbold n{\isasymlbrace}\isabound{c}{\isasymrbrace}{\isacharparenright}{\kern0pt}{\isacharparenright}{\kern0pt}\ {\isacharequal}{\kern0pt}\ \isaconst{prf{\isacharunderscore}{\kern0pt}derives{\isachardot}{\kern0pt}proves}\ {\isacharparenleft}{\kern0pt}\isaconst{sri{\isacharunderscore}{\kern0pt}host{\isachardot}{\kern0pt}sri{\isacharunderscore}{\kern0pt}derives}\ \isaconst{sc{\isacharunderscore}{\kern0pt}E}\ \isaconst{sc{\isacharunderscore}{\kern0pt}ar}\ {\isacharparenleft}{\kern0pt}\isaconst{sc{\isacharunderscore}{\kern0pt}ante}\ \isaconst{sc{\isacharunderscore}{\kern0pt}AQ}\ \isaconst{sc{\isacharunderscore}{\kern0pt}RQ}{\isacharparenright}{\kern0pt}\ {\isacharparenleft}{\kern0pt}\isaconst{sri{\isacharunderscore}{\kern0pt}tab{\isachardot}{\kern0pt}sgf{\isacharunderscore}{\kern0pt}gfix}\ \isaconst{sc{\isacharunderscore}{\kern0pt}E}\ \isaconst{sc{\isacharunderscore}{\kern0pt}ar}{\isacharparenright}{\kern0pt}\ {\isacharparenleft}{\kern0pt}{\isasymlambda}{\isacharunderscore}{\kern0pt}\ {\isacharunderscore}{\kern0pt}{\isachardot}{\kern0pt}\ {\isacharbrackleft}{\kern0pt}{\isacharbrackright}{\kern0pt}{\isacharparenright}{\kern0pt}{\isacharparenright}{\kern0pt}\ \isabound{P}\ {\isasymemptyset}\ \isabound{c}{\isacharparenright}{\kern0pt}}%
}%
\SNIP{SIGA-Paper-Statements:thm:sgsc-WF-0}{%
\isakeywordONE{thm}\isamarkupfalse%
\ sgsc{\isacharunderscore}{\kern0pt}WF%
\isanewline%
}%
\SNIP{SIGA-Paper-Statements:thm:sgsc-WF-1}{%
\isa{\isaconst{prf{\isacharunderscore}{\kern0pt}derives{\isachardot}{\kern0pt}entails}\ {\isacharparenleft}{\kern0pt}\isaconst{sri{\isacharunderscore}{\kern0pt}host{\isachardot}{\kern0pt}sri{\isacharunderscore}{\kern0pt}derives}\ \isaconst{sc{\isacharunderscore}{\kern0pt}E}\ \isaconst{sc{\isacharunderscore}{\kern0pt}ar}\ {\isacharparenleft}{\kern0pt}\isaconst{sc{\isacharunderscore}{\kern0pt}ante}\ \isaconst{sc{\isacharunderscore}{\kern0pt}AQ}\ \isaconst{sc{\isacharunderscore}{\kern0pt}RQ}{\isacharparenright}{\kern0pt}\ {\isacharparenleft}{\kern0pt}\isaconst{sri{\isacharunderscore}{\kern0pt}tab{\isachardot}{\kern0pt}sgf{\isacharunderscore}{\kern0pt}gfix}\ \isaconst{sc{\isacharunderscore}{\kern0pt}E}\ \isaconst{sc{\isacharunderscore}{\kern0pt}ar}{\isacharparenright}{\kern0pt}\ {\isacharparenleft}{\kern0pt}{\isasymlambda}{\isacharunderscore}{\kern0pt}\ {\isacharunderscore}{\kern0pt}{\isachardot}{\kern0pt}\ {\isacharbrackleft}{\kern0pt}{\isacharbrackright}{\kern0pt}{\isacharparenright}{\kern0pt}{\isacharparenright}{\kern0pt}\ {\isasymemptyset}\ {\isacharparenleft}{\kern0pt}\isaconst{trmWF}\ \isaconst{trmNatD}\ {\isacharparenleft}{\kern0pt}\isaconst{pkR}\ {\isacharparenleft}{\kern0pt}\isaconst{pjLtIdx}\ \isaconst{otqVIdx}\ \isaconst{otq{\isadigit{3}}Idx}{\isacharparenright}{\kern0pt}{\isacharparenright}{\kern0pt}{\isacharparenright}{\kern0pt}}%
}%
\SNIP{SIGA-Paper-Statements:thm:sgsc-separation-0}{%
\isakeywordONE{thm}\isamarkupfalse%
\ sgsc{\isacharunderscore}{\kern0pt}separation%
\isanewline%
}%
\SNIP{SIGA-Paper-Statements:thm:sgsc-separation-1}{%
\isa{\isaconst{prf{\isacharunderscore}{\kern0pt}derives{\isachardot}{\kern0pt}entails}\ {\isacharparenleft}{\kern0pt}\isaconst{sri{\isacharunderscore}{\kern0pt}host{\isachardot}{\kern0pt}sri{\isacharunderscore}{\kern0pt}derives}\ \isaconst{sc{\isacharunderscore}{\kern0pt}E}\ \isaconst{sc{\isacharunderscore}{\kern0pt}ar}\ {\isacharparenleft}{\kern0pt}\isaconst{sc{\isacharunderscore}{\kern0pt}ante}\ \isaconst{sc{\isacharunderscore}{\kern0pt}AQ}\ \isaconst{sc{\isacharunderscore}{\kern0pt}RQ}{\isacharparenright}{\kern0pt}\ {\isacharparenleft}{\kern0pt}\isaconst{sri{\isacharunderscore}{\kern0pt}tab{\isachardot}{\kern0pt}sgf{\isacharunderscore}{\kern0pt}gfix}\ \isaconst{sc{\isacharunderscore}{\kern0pt}E}\ \isaconst{sc{\isacharunderscore}{\kern0pt}ar}{\isacharparenright}{\kern0pt}\ {\isacharparenleft}{\kern0pt}{\isasymlambda}{\isacharunderscore}{\kern0pt}\ {\isacharunderscore}{\kern0pt}{\isachardot}{\kern0pt}\ {\isacharbrackleft}{\kern0pt}{\isacharbrackright}{\kern0pt}{\isacharparenright}{\kern0pt}{\isacharparenright}{\kern0pt}\ {\isasymemptyset}\ {\isacharparenleft}{\kern0pt}\isaconst{trmWF}\ \isaconst{trmNatD}\ {\isacharparenleft}{\kern0pt}\isaconst{pkR}\ {\isacharparenleft}{\kern0pt}\isaconst{pjLtIdx}\ \isaconst{otqVIdx}\ \isaconst{otq{\isadigit{3}}Idx}{\isacharparenright}{\kern0pt}{\isacharparenright}{\kern0pt}{\isacharparenright}{\kern0pt}\ {\isasymand}\ {\isasymnot}\ \isaconst{prf{\isacharunderscore}{\kern0pt}derives{\isachardot}{\kern0pt}entails}\ \isaconst{gi{\isachardot}{\kern0pt}derives}\ {\isasymemptyset}\ {\isacharparenleft}{\kern0pt}\isaconst{trmWF}\ \isaconst{trmNatD}\ {\isacharparenleft}{\kern0pt}\isaconst{pkR}\ {\isacharparenleft}{\kern0pt}\isaconst{pjLtIdx}\ \isaconst{otqVIdx}\ \isaconst{otq{\isadigit{3}}Idx}{\isacharparenright}{\kern0pt}{\isacharparenright}{\kern0pt}{\isacharparenright}{\kern0pt}\ {\isasymand}\ {\isacharparenleft}{\kern0pt}{\isasymforall}\isabound{{\isasymGamma}}\ \isabound{c}{\isachardot}{\kern0pt}\ \isaconst{prf{\isacharunderscore}{\kern0pt}derives{\isachardot}{\kern0pt}entails}\ \isaconst{gi{\isachardot}{\kern0pt}derives}\ \isabound{{\isasymGamma}}\ \isabound{c}\ {\isasymlongrightarrow}\ \isaconst{prf{\isacharunderscore}{\kern0pt}derives{\isachardot}{\kern0pt}entails}\ {\isacharparenleft}{\kern0pt}\isaconst{sri{\isacharunderscore}{\kern0pt}host{\isachardot}{\kern0pt}sri{\isacharunderscore}{\kern0pt}derives}\ \isaconst{sc{\isacharunderscore}{\kern0pt}E}\ \isaconst{sc{\isacharunderscore}{\kern0pt}ar}\ {\isacharparenleft}{\kern0pt}\isaconst{sc{\isacharunderscore}{\kern0pt}ante}\ \isaconst{sc{\isacharunderscore}{\kern0pt}AQ}\ \isaconst{sc{\isacharunderscore}{\kern0pt}RQ}{\isacharparenright}{\kern0pt}\ {\isacharparenleft}{\kern0pt}\isaconst{sri{\isacharunderscore}{\kern0pt}tab{\isachardot}{\kern0pt}sgf{\isacharunderscore}{\kern0pt}gfix}\ \isaconst{sc{\isacharunderscore}{\kern0pt}E}\ \isaconst{sc{\isacharunderscore}{\kern0pt}ar}{\isacharparenright}{\kern0pt}\ {\isacharparenleft}{\kern0pt}{\isasymlambda}{\isacharunderscore}{\kern0pt}\ {\isacharunderscore}{\kern0pt}{\isachardot}{\kern0pt}\ {\isacharbrackleft}{\kern0pt}{\isacharbrackright}{\kern0pt}{\isacharparenright}{\kern0pt}{\isacharparenright}{\kern0pt}\ \isabound{{\isasymGamma}}\ \isabound{c}{\isacharparenright}{\kern0pt}}%
}%
\SNIP{SIGA-Paper-Statements:thm:itb-not-proof-grounded-0}{%
\isakeywordONE{thm}\isamarkupfalse%
\ itb{\isacharunderscore}{\kern0pt}not{\isacharunderscore}{\kern0pt}proof{\isacharunderscore}{\kern0pt}grounded%
\isanewline%
}%
\SNIP{SIGA-Paper-Statements:thm:itb-not-proof-grounded-1}{%
\isa{{\isasymnexists}\isabound{S}\ \isabound{X}{\isachardot}{\kern0pt}\ \isaconst{gsem{\isacharunderscore}{\kern0pt}sound}\ \isabound{S}\ \isabound{X}\ {\isasymand}\ {\isacharparenleft}{\kern0pt}{\isasymforall}\isabound{P}\ \isabound{H}\ \isabound{c}{\isachardot}{\kern0pt}\ \isaconst{itb{\isachardot}{\kern0pt}itb{\isacharunderscore}{\kern0pt}derives}\ \isabound{P}\ \isabound{H}\ \isabound{c}\ {\isasymlongrightarrow}\ \isabound{S}\ \isabound{P}\ \isabound{H}\ \isabound{c}{\isacharparenright}{\kern0pt}}%
}%
\SNIP{SIGA-Paper-Statements:context:rga+79-0}{%
\isakeywordONE{context}\isamarkupfalse%
\ rga%
}%
\SNIP{SIGA-Paper-Statements:thm:lcd-Sin-0}{%
\isakeywordONE{thm}\isamarkupfalse%
\ lcd{\isacharunderscore}{\kern0pt}Sin%
\isanewline%
}%
\SNIP{SIGA-Paper-Statements:thm:lcd-Sin-1}{%
\isa{\isaconst{wfcW}\ {\isacharparenleft}{\kern0pt}\isaconst{wftx}\ {\isacharbraceleft}{\kern0pt}{\isadigit{1}}{\isadigit{0}}{\isacharcomma}{\kern0pt}\ {\isadigit{1}}{\isadigit{1}}{\isacharbraceright}{\kern0pt}{\isacharparenright}{\kern0pt}\ \isavar{{\isasymGamma}}\ {\isasymLongrightarrow}\ \isaconst{prf{\isacharunderscore}{\kern0pt}derives{\isachardot}{\kern0pt}entails}\ {\isacharparenleft}{\kern0pt}\isaconst{sri{\isacharunderscore}{\kern0pt}host{\isachardot}{\kern0pt}sri{\isacharunderscore}{\kern0pt}derives}\ {\isacharbraceleft}{\kern0pt}{\isadigit{1}}{\isadigit{0}}{\isacharcomma}{\kern0pt}\ {\isadigit{1}}{\isadigit{1}}{\isacharbraceright}{\kern0pt}\ \isaconst{lvnAr}\ {\isacharparenleft}{\kern0pt}\isaconst{lvgAnte}\ \isaconst{sri{\isacharunderscore}{\kern0pt}cnfR}\ {\isacharparenleft}{\kern0pt}\isaconst{lvgKU}\ \isaconst{sri{\isacharunderscore}{\kern0pt}cnfR}{\isacharparenright}{\kern0pt}\ {\isacharparenleft}{\kern0pt}\isaconst{lvgKH}\ \isaconst{sri{\isacharunderscore}{\kern0pt}cnfR}{\isacharparenright}{\kern0pt}{\isacharparenright}{\kern0pt}\ {\isacharparenleft}{\kern0pt}\isaconst{sri{\isacharunderscore}{\kern0pt}tab{\isachardot}{\kern0pt}sgf{\isacharunderscore}{\kern0pt}gfix}\ {\isacharbraceleft}{\kern0pt}{\isadigit{1}}{\isadigit{0}}{\isacharcomma}{\kern0pt}\ {\isadigit{1}}{\isadigit{1}}{\isacharbraceright}{\kern0pt}\ \isaconst{lvnAr}{\isacharparenright}{\kern0pt}\ {\isacharparenleft}{\kern0pt}{\isasymlambda}{\isacharunderscore}{\kern0pt}\ {\isacharunderscore}{\kern0pt}{\isachardot}{\kern0pt}\ {\isacharbrackleft}{\kern0pt}{\isacharbrackright}{\kern0pt}{\isacharparenright}{\kern0pt}{\isacharparenright}{\kern0pt}\ \isavar{{\isasymGamma}}\ {\isacharparenleft}{\kern0pt}\isaconst{lvw{\isacharunderscore}{\kern0pt}SinSg}\ \isaconst{sri{\isacharunderscore}{\kern0pt}cnfR}{\isacharparenright}{\kern0pt}}%
}%
\SNIP{SIGA-Paper-Statements:thm:lcd-Sout-0}{%
\isakeywordONE{thm}\isamarkupfalse%
\ lcd{\isacharunderscore}{\kern0pt}Sout%
\isanewline%
}%
\SNIP{SIGA-Paper-Statements:thm:lcd-Sout-1}{%
\isa{\isaconst{wfcW}\ {\isacharparenleft}{\kern0pt}\isaconst{wftx}\ {\isacharbraceleft}{\kern0pt}{\isadigit{1}}{\isadigit{0}}{\isacharcomma}{\kern0pt}\ {\isadigit{1}}{\isadigit{1}}{\isacharbraceright}{\kern0pt}{\isacharparenright}{\kern0pt}\ \isavar{{\isasymGamma}}\ {\isasymLongrightarrow}\ \isaconst{prf{\isacharunderscore}{\kern0pt}derives{\isachardot}{\kern0pt}entails}\ {\isacharparenleft}{\kern0pt}\isaconst{sri{\isacharunderscore}{\kern0pt}host{\isachardot}{\kern0pt}sri{\isacharunderscore}{\kern0pt}derives}\ {\isacharbraceleft}{\kern0pt}{\isadigit{1}}{\isadigit{0}}{\isacharcomma}{\kern0pt}\ {\isadigit{1}}{\isadigit{1}}{\isacharbraceright}{\kern0pt}\ \isaconst{lvnAr}\ {\isacharparenleft}{\kern0pt}\isaconst{lvgAnte}\ \isaconst{sri{\isacharunderscore}{\kern0pt}cnfR}\ {\isacharparenleft}{\kern0pt}\isaconst{lvgKU}\ \isaconst{sri{\isacharunderscore}{\kern0pt}cnfR}{\isacharparenright}{\kern0pt}\ {\isacharparenleft}{\kern0pt}\isaconst{lvgKH}\ \isaconst{sri{\isacharunderscore}{\kern0pt}cnfR}{\isacharparenright}{\kern0pt}{\isacharparenright}{\kern0pt}\ {\isacharparenleft}{\kern0pt}\isaconst{sri{\isacharunderscore}{\kern0pt}tab{\isachardot}{\kern0pt}sgf{\isacharunderscore}{\kern0pt}gfix}\ {\isacharbraceleft}{\kern0pt}{\isadigit{1}}{\isadigit{0}}{\isacharcomma}{\kern0pt}\ {\isadigit{1}}{\isadigit{1}}{\isacharbraceright}{\kern0pt}\ \isaconst{lvnAr}{\isacharparenright}{\kern0pt}\ {\isacharparenleft}{\kern0pt}{\isasymlambda}{\isacharunderscore}{\kern0pt}\ {\isacharunderscore}{\kern0pt}{\isachardot}{\kern0pt}\ {\isacharbrackleft}{\kern0pt}{\isacharbrackright}{\kern0pt}{\isacharparenright}{\kern0pt}{\isacharparenright}{\kern0pt}\ \isavar{{\isasymGamma}}\ {\isacharparenleft}{\kern0pt}\isaconst{lvw{\isacharunderscore}{\kern0pt}SoutSg}\ \isaconst{sri{\isacharunderscore}{\kern0pt}cnfR}{\isacharparenright}{\kern0pt}}%
}%
\SNIP{SIGA-Paper-Statements:context:lvg0+7-0}{%
\isakeywordONE{context}\isamarkupfalse%
\ lvg{\isadigit{0}}%
}%
\SNIP{SIGA-Paper-Statements:thm:lcz-indg-0}{%
\isakeywordONE{thm}\isamarkupfalse%
\ lcz{\isacharunderscore}{\kern0pt}indg%
\isanewline%
}%
\SNIP{SIGA-Paper-Statements:thm:lcz-indg-1}{%
\isa{{\isasymlbrakk}\isaconst{lvgAccLaw}\ \isafree{Rv}{\isacharsemicolon}{\kern0pt}\ \isaconst{Syntax{\isacharunderscore}{\kern0pt}Term{\isachardot}{\kern0pt}closed}\ {\isacharparenleft}{\kern0pt}\isactrlbold {\isasymlambda}\isavar{M}{\isacharparenright}{\kern0pt}{\isacharsemicolon}{\kern0pt}\ \isaconst{wftx}\ {\isacharbraceleft}{\kern0pt}{\isadigit{1}}{\isadigit{0}}{\isacharcomma}{\kern0pt}\ {\isadigit{1}}{\isadigit{1}}{\isacharbraceright}{\kern0pt}\ \isavar{M}{\isacharsemicolon}{\kern0pt}\ \isaconst{lbm{\isacharunderscore}{\kern0pt}StepPg}\ \isafree{Rv}\ \isavar{M}\ \isavar{bd}{\isacharsemicolon}{\kern0pt}\ \isaconst{wfcW}\ {\isacharparenleft}{\kern0pt}\isaconst{wftx}\ {\isacharbraceleft}{\kern0pt}{\isadigit{1}}{\isadigit{0}}{\isacharcomma}{\kern0pt}\ {\isadigit{1}}{\isadigit{1}}{\isacharbraceright}{\kern0pt}{\isacharparenright}{\kern0pt}\ \isavar{{\isasymGamma}}{\isacharsemicolon}{\kern0pt}\ \isaconst{wft}\ \isavar{y}{\isacharsemicolon}{\kern0pt}\ \isaconst{prf{\isacharunderscore}{\kern0pt}derives{\isachardot}{\kern0pt}entails}\ {\isacharparenleft}{\kern0pt}\isaconst{sri{\isacharunderscore}{\kern0pt}host{\isachardot}{\kern0pt}sri{\isacharunderscore}{\kern0pt}derives}\ {\isacharbraceleft}{\kern0pt}{\isadigit{1}}{\isadigit{0}}{\isacharcomma}{\kern0pt}\ {\isadigit{1}}{\isadigit{1}}{\isacharbraceright}{\kern0pt}\ \isaconst{lvnAr}\ {\isacharparenleft}{\kern0pt}\isaconst{lvgAnte}\ \isafree{Rv}\ {\isacharparenleft}{\kern0pt}\isaconst{lvgKU}\ \isafree{Rv}{\isacharparenright}{\kern0pt}\ {\isacharparenleft}{\kern0pt}\isaconst{lvgKH}\ \isafree{Rv}{\isacharparenright}{\kern0pt}{\isacharparenright}{\kern0pt}\ {\isacharparenleft}{\kern0pt}\isaconst{sri{\isacharunderscore}{\kern0pt}tab{\isachardot}{\kern0pt}sgf{\isacharunderscore}{\kern0pt}gfix}\ {\isacharbraceleft}{\kern0pt}{\isadigit{1}}{\isadigit{0}}{\isacharcomma}{\kern0pt}\ {\isadigit{1}}{\isadigit{1}}{\isacharbraceright}{\kern0pt}\ \isaconst{lvnAr}{\isacharparenright}{\kern0pt}\ \isavar{bd}{\isacharparenright}{\kern0pt}\ \isavar{{\isasymGamma}}\ {\isacharparenleft}{\kern0pt}\isavar{y}\ \isactrlbold N{\isacharparenright}{\kern0pt}{\isasymrbrakk}\ {\isasymLongrightarrow}\ \isaconst{prf{\isacharunderscore}{\kern0pt}derives{\isachardot}{\kern0pt}entails}\ {\isacharparenleft}{\kern0pt}\isaconst{sri{\isacharunderscore}{\kern0pt}host{\isachardot}{\kern0pt}sri{\isacharunderscore}{\kern0pt}derives}\ {\isacharbraceleft}{\kern0pt}{\isadigit{1}}{\isadigit{0}}{\isacharcomma}{\kern0pt}\ {\isadigit{1}}{\isadigit{1}}{\isacharbraceright}{\kern0pt}\ \isaconst{lvnAr}\ {\isacharparenleft}{\kern0pt}\isaconst{lvgAnte}\ \isafree{Rv}\ {\isacharparenleft}{\kern0pt}\isaconst{lvgKU}\ \isafree{Rv}{\isacharparenright}{\kern0pt}\ {\isacharparenleft}{\kern0pt}\isaconst{lvgKH}\ \isafree{Rv}{\isacharparenright}{\kern0pt}{\isacharparenright}{\kern0pt}\ {\isacharparenleft}{\kern0pt}\isaconst{sri{\isacharunderscore}{\kern0pt}tab{\isachardot}{\kern0pt}sgf{\isacharunderscore}{\kern0pt}gfix}\ {\isacharbraceleft}{\kern0pt}{\isadigit{1}}{\isadigit{0}}{\isacharcomma}{\kern0pt}\ {\isadigit{1}}{\isadigit{1}}{\isacharbraceright}{\kern0pt}\ \isaconst{lvnAr}{\isacharparenright}{\kern0pt}\ \isavar{bd}{\isacharparenright}{\kern0pt}\ \isavar{{\isasymGamma}}\ {\isacharparenleft}{\kern0pt}\isaconst{bsub}\ \isavar{y}\ \isavar{M}{\isacharparenright}{\kern0pt}}%
}%
\SNIP{SIGA-Paper-Statements:context:rga+80-0}{%
\isakeywordONE{context}\isamarkupfalse%
\ rga%
}%
\SNIP{SIGA-Paper-Statements:thm:lcd-ind-0}{%
\isakeywordONE{thm}\isamarkupfalse%
\ lcd{\isacharunderscore}{\kern0pt}ind%
\isanewline%
}%
\SNIP{SIGA-Paper-Statements:thm:lcd-ind-1}{%
\isa{{\isasymlbrakk}\isaconst{Syntax{\isacharunderscore}{\kern0pt}Term{\isachardot}{\kern0pt}closed}\ {\isacharparenleft}{\kern0pt}\isactrlbold {\isasymlambda}\isavar{M}{\isacharparenright}{\kern0pt}{\isacharsemicolon}{\kern0pt}\ \isaconst{wftx}\ {\isacharbraceleft}{\kern0pt}{\isadigit{1}}{\isadigit{0}}{\isacharcomma}{\kern0pt}\ {\isadigit{1}}{\isadigit{1}}{\isacharbraceright}{\kern0pt}\ \isavar{M}{\isacharsemicolon}{\kern0pt}\ \isaconst{lbm{\isacharunderscore}{\kern0pt}StepPg}\ \isaconst{sri{\isacharunderscore}{\kern0pt}cnfR}\ \isavar{M}\ \isavar{bd}{\isacharsemicolon}{\kern0pt}\ \isaconst{wfcW}\ {\isacharparenleft}{\kern0pt}\isaconst{wftx}\ {\isacharbraceleft}{\kern0pt}{\isadigit{1}}{\isadigit{0}}{\isacharcomma}{\kern0pt}\ {\isadigit{1}}{\isadigit{1}}{\isacharbraceright}{\kern0pt}{\isacharparenright}{\kern0pt}\ \isavar{{\isasymGamma}}{\isacharsemicolon}{\kern0pt}\ \isaconst{wft}\ \isavar{y}{\isacharsemicolon}{\kern0pt}\ \isaconst{prf{\isacharunderscore}{\kern0pt}derives{\isachardot}{\kern0pt}entails}\ {\isacharparenleft}{\kern0pt}\isaconst{sri{\isacharunderscore}{\kern0pt}host{\isachardot}{\kern0pt}sri{\isacharunderscore}{\kern0pt}derives}\ {\isacharbraceleft}{\kern0pt}{\isadigit{1}}{\isadigit{0}}{\isacharcomma}{\kern0pt}\ {\isadigit{1}}{\isadigit{1}}{\isacharbraceright}{\kern0pt}\ \isaconst{lvnAr}\ {\isacharparenleft}{\kern0pt}\isaconst{lvgAnte}\ \isaconst{sri{\isacharunderscore}{\kern0pt}cnfR}\ {\isacharparenleft}{\kern0pt}\isaconst{lvgKU}\ \isaconst{sri{\isacharunderscore}{\kern0pt}cnfR}{\isacharparenright}{\kern0pt}\ {\isacharparenleft}{\kern0pt}\isaconst{lvgKH}\ \isaconst{sri{\isacharunderscore}{\kern0pt}cnfR}{\isacharparenright}{\kern0pt}{\isacharparenright}{\kern0pt}\ {\isacharparenleft}{\kern0pt}\isaconst{sri{\isacharunderscore}{\kern0pt}tab{\isachardot}{\kern0pt}sgf{\isacharunderscore}{\kern0pt}gfix}\ {\isacharbraceleft}{\kern0pt}{\isadigit{1}}{\isadigit{0}}{\isacharcomma}{\kern0pt}\ {\isadigit{1}}{\isadigit{1}}{\isacharbraceright}{\kern0pt}\ \isaconst{lvnAr}{\isacharparenright}{\kern0pt}\ \isavar{bd}{\isacharparenright}{\kern0pt}\ \isavar{{\isasymGamma}}\ {\isacharparenleft}{\kern0pt}\isavar{y}\ \isactrlbold N{\isacharparenright}{\kern0pt}{\isasymrbrakk}\ {\isasymLongrightarrow}\ \isaconst{prf{\isacharunderscore}{\kern0pt}derives{\isachardot}{\kern0pt}entails}\ {\isacharparenleft}{\kern0pt}\isaconst{sri{\isacharunderscore}{\kern0pt}host{\isachardot}{\kern0pt}sri{\isacharunderscore}{\kern0pt}derives}\ {\isacharbraceleft}{\kern0pt}{\isadigit{1}}{\isadigit{0}}{\isacharcomma}{\kern0pt}\ {\isadigit{1}}{\isadigit{1}}{\isacharbraceright}{\kern0pt}\ \isaconst{lvnAr}\ {\isacharparenleft}{\kern0pt}\isaconst{lvgAnte}\ \isaconst{sri{\isacharunderscore}{\kern0pt}cnfR}\ {\isacharparenleft}{\kern0pt}\isaconst{lvgKU}\ \isaconst{sri{\isacharunderscore}{\kern0pt}cnfR}{\isacharparenright}{\kern0pt}\ {\isacharparenleft}{\kern0pt}\isaconst{lvgKH}\ \isaconst{sri{\isacharunderscore}{\kern0pt}cnfR}{\isacharparenright}{\kern0pt}{\isacharparenright}{\kern0pt}\ {\isacharparenleft}{\kern0pt}\isaconst{sri{\isacharunderscore}{\kern0pt}tab{\isachardot}{\kern0pt}sgf{\isacharunderscore}{\kern0pt}gfix}\ {\isacharbraceleft}{\kern0pt}{\isadigit{1}}{\isadigit{0}}{\isacharcomma}{\kern0pt}\ {\isadigit{1}}{\isadigit{1}}{\isacharbraceright}{\kern0pt}\ \isaconst{lvnAr}{\isacharparenright}{\kern0pt}\ \isavar{bd}{\isacharparenright}{\kern0pt}\ \isavar{{\isasymGamma}}\ {\isacharparenleft}{\kern0pt}\isaconst{bsub}\ \isavar{y}\ \isavar{M}{\isacharparenright}{\kern0pt}}%
}%
\SNIP{SIGA-Paper-Statements:context:lvg+12-0}{%
\isakeywordONE{context}\isamarkupfalse%
\ lvg%
}%
\SNIP{SIGA-Paper-Statements:thm:tcs-set-all-0}{%
\isakeywordONE{thm}\isamarkupfalse%
\ tcs{\isacharunderscore}{\kern0pt}set{\isacharunderscore}{\kern0pt}all%
\isanewline%
}%
\SNIP{SIGA-Paper-Statements:thm:tcs-set-all-1}{%
\isa{\isaconst{wfcW}\ {\isacharparenleft}{\kern0pt}\isaconst{wftx}\ {\isacharbraceleft}{\kern0pt}{\isadigit{1}}{\isadigit{0}}{\isacharcomma}{\kern0pt}\ {\isadigit{1}}{\isadigit{1}}{\isacharbraceright}{\kern0pt}{\isacharparenright}{\kern0pt}\ \isavar{{\isasymGamma}}\ {\isasymLongrightarrow}\ \isaconst{prf{\isacharunderscore}{\kern0pt}derives{\isachardot}{\kern0pt}entails}\ {\isacharparenleft}{\kern0pt}\isaconst{sri{\isacharunderscore}{\kern0pt}host{\isachardot}{\kern0pt}sri{\isacharunderscore}{\kern0pt}derives}\ {\isacharbraceleft}{\kern0pt}{\isadigit{1}}{\isadigit{0}}{\isacharcomma}{\kern0pt}\ {\isadigit{1}}{\isadigit{1}}{\isacharbraceright}{\kern0pt}\ \isaconst{lvnAr}\ {\isacharparenleft}{\kern0pt}\isaconst{lvgAnte}\ \isafree{Rv}\ {\isacharparenleft}{\kern0pt}\isaconst{lvgKU}\ \isafree{Rv}{\isacharparenright}{\kern0pt}\ {\isacharparenleft}{\kern0pt}\isaconst{lvgKH}\ \isafree{Rv}{\isacharparenright}{\kern0pt}{\isacharparenright}{\kern0pt}\ {\isacharparenleft}{\kern0pt}\isaconst{sri{\isacharunderscore}{\kern0pt}tab{\isachardot}{\kern0pt}sgf{\isacharunderscore}{\kern0pt}gfix}\ {\isacharbraceleft}{\kern0pt}{\isadigit{1}}{\isadigit{0}}{\isacharcomma}{\kern0pt}\ {\isadigit{1}}{\isadigit{1}}{\isacharbraceright}{\kern0pt}\ \isaconst{lvnAr}{\isacharparenright}{\kern0pt}\ {\isacharparenleft}{\kern0pt}{\isasymlambda}{\isacharunderscore}{\kern0pt}\ {\isacharunderscore}{\kern0pt}{\isachardot}{\kern0pt}\ {\isacharbrackleft}{\kern0pt}{\isacharbrackright}{\kern0pt}{\isacharparenright}{\kern0pt}{\isacharparenright}{\kern0pt}\ \isavar{{\isasymGamma}}\ {\isacharparenleft}{\kern0pt}\isactrlbold A\ \isactrlbold {\isasymcdot}\ {\isacharparenleft}{\kern0pt}\isactrlbold {\isasymlambda}\isaconst{tc{\isadigit{0}}{\isacharunderscore}{\kern0pt}Set}\ {\isacharparenleft}{\kern0pt}\isaconst{tc{\isadigit{0}}{\isacharunderscore}{\kern0pt}tc}\ \isactrlbold v\isactrlsub {\isadigit{0}}\ \isaconst{tc{\isadigit{0}}{\isacharunderscore}{\kern0pt}cS}{\isacharparenright}{\kern0pt}{\isacharparenright}{\kern0pt}{\isacharparenright}{\kern0pt}}%
}%
\SNIP{SIGA-Paper-Statements:context:rga+81-0}{%
\isakeywordONE{context}\isamarkupfalse%
\ rga%
}%
\SNIP{SIGA-Paper-Statements:thm:tcs-set-all-cnf-0}{%
\isakeywordONE{thm}\isamarkupfalse%
\ tcs{\isacharunderscore}{\kern0pt}set{\isacharunderscore}{\kern0pt}all{\isacharunderscore}{\kern0pt}cnf%
\isanewline%
}%
\SNIP{SIGA-Paper-Statements:thm:tcs-set-all-cnf-1}{%
\isa{\isaconst{wfcW}\ {\isacharparenleft}{\kern0pt}\isaconst{wftx}\ {\isacharbraceleft}{\kern0pt}{\isadigit{1}}{\isadigit{0}}{\isacharcomma}{\kern0pt}\ {\isadigit{1}}{\isadigit{1}}{\isacharbraceright}{\kern0pt}{\isacharparenright}{\kern0pt}\ \isavar{{\isasymGamma}}\ {\isasymLongrightarrow}\ \isaconst{prf{\isacharunderscore}{\kern0pt}derives{\isachardot}{\kern0pt}entails}\ {\isacharparenleft}{\kern0pt}\isaconst{sri{\isacharunderscore}{\kern0pt}host{\isachardot}{\kern0pt}sri{\isacharunderscore}{\kern0pt}derives}\ {\isacharbraceleft}{\kern0pt}{\isadigit{1}}{\isadigit{0}}{\isacharcomma}{\kern0pt}\ {\isadigit{1}}{\isadigit{1}}{\isacharbraceright}{\kern0pt}\ \isaconst{lvnAr}\ {\isacharparenleft}{\kern0pt}\isaconst{lvgAnte}\ \isaconst{sri{\isacharunderscore}{\kern0pt}cnfR}\ {\isacharparenleft}{\kern0pt}\isaconst{lvgKU}\ \isaconst{sri{\isacharunderscore}{\kern0pt}cnfR}{\isacharparenright}{\kern0pt}\ {\isacharparenleft}{\kern0pt}\isaconst{lvgKH}\ \isaconst{sri{\isacharunderscore}{\kern0pt}cnfR}{\isacharparenright}{\kern0pt}{\isacharparenright}{\kern0pt}\ {\isacharparenleft}{\kern0pt}\isaconst{sri{\isacharunderscore}{\kern0pt}tab{\isachardot}{\kern0pt}sgf{\isacharunderscore}{\kern0pt}gfix}\ {\isacharbraceleft}{\kern0pt}{\isadigit{1}}{\isadigit{0}}{\isacharcomma}{\kern0pt}\ {\isadigit{1}}{\isadigit{1}}{\isacharbraceright}{\kern0pt}\ \isaconst{lvnAr}{\isacharparenright}{\kern0pt}\ {\isacharparenleft}{\kern0pt}{\isasymlambda}{\isacharunderscore}{\kern0pt}\ {\isacharunderscore}{\kern0pt}{\isachardot}{\kern0pt}\ {\isacharbrackleft}{\kern0pt}{\isacharbrackright}{\kern0pt}{\isacharparenright}{\kern0pt}{\isacharparenright}{\kern0pt}\ \isavar{{\isasymGamma}}\ {\isacharparenleft}{\kern0pt}\isactrlbold A\ \isactrlbold {\isasymcdot}\ {\isacharparenleft}{\kern0pt}\isactrlbold {\isasymlambda}\isaconst{tc{\isadigit{0}}{\isacharunderscore}{\kern0pt}Set}\ {\isacharparenleft}{\kern0pt}\isaconst{tc{\isadigit{0}}{\isacharunderscore}{\kern0pt}tc}\ \isactrlbold v\isactrlsub {\isadigit{0}}\ \isaconst{tc{\isadigit{0}}{\isacharunderscore}{\kern0pt}cS}{\isacharparenright}{\kern0pt}{\isacharparenright}{\kern0pt}{\isacharparenright}{\kern0pt}}%
}%
\SNIP{SIGA-Paper-Statements:thm:lcd-proper-om-om1-0}{%
\isakeywordONE{thm}\isamarkupfalse%
\ lcd{\isacharunderscore}{\kern0pt}proper{\isacharunderscore}{\kern0pt}om{\isacharunderscore}{\kern0pt}om{\isadigit{1}}%
\isanewline%
}%
\SNIP{SIGA-Paper-Statements:thm:lcd-proper-om-om1-1}{%
\isa{{\isacharparenleft}{\kern0pt}{\isasymforall}\isabound{{\isasymGamma}}\ \isabound{{\isasymphi}}{\isachardot}{\kern0pt}\ \isaconst{prf{\isacharunderscore}{\kern0pt}derives{\isachardot}{\kern0pt}entails}\ {\isacharparenleft}{\kern0pt}\isaconst{sri{\isacharunderscore}{\kern0pt}host{\isachardot}{\kern0pt}sri{\isacharunderscore}{\kern0pt}derives}\ {\isacharbraceleft}{\kern0pt}{\isadigit{1}}{\isadigit{0}}{\isacharcomma}{\kern0pt}\ {\isadigit{1}}{\isadigit{1}}{\isacharbraceright}{\kern0pt}\ \isaconst{lvnAr}\ {\isacharparenleft}{\kern0pt}\isaconst{lvgAnte}\ \isaconst{sri{\isacharunderscore}{\kern0pt}cnfR}\ {\isacharparenleft}{\kern0pt}\isaconst{lvgKU}\ \isaconst{sri{\isacharunderscore}{\kern0pt}cnfR}{\isacharparenright}{\kern0pt}\ {\isacharparenleft}{\kern0pt}\isaconst{lvgKH}\ \isaconst{sri{\isacharunderscore}{\kern0pt}cnfR}{\isacharparenright}{\kern0pt}{\isacharparenright}{\kern0pt}\ {\isacharparenleft}{\kern0pt}\isaconst{sri{\isacharunderscore}{\kern0pt}tab{\isachardot}{\kern0pt}sgf{\isacharunderscore}{\kern0pt}gfix}\ {\isacharbraceleft}{\kern0pt}{\isadigit{1}}{\isadigit{0}}{\isacharcomma}{\kern0pt}\ {\isadigit{1}}{\isadigit{1}}{\isacharbraceright}{\kern0pt}\ \isaconst{lvnAr}{\isacharparenright}{\kern0pt}\ {\isacharparenleft}{\kern0pt}\isaconst{lvgB}\ \isaconst{sri{\isacharunderscore}{\kern0pt}cnfR}\ {\isacharparenleft}{\kern0pt}\isaconst{veb{\isacharunderscore}{\kern0pt}code}\ {\isacharparenleft}{\kern0pt}\isaconst{VPhi}\ \isaconst{VZ}\ {\isacharparenleft}{\kern0pt}\isaconst{vfin}\ {\isadigit{1}}{\isacharparenright}{\kern0pt}\ \isaconst{VZ}{\isacharparenright}{\kern0pt}{\isacharparenright}{\kern0pt}{\isacharparenright}{\kern0pt}{\isacharparenright}{\kern0pt}\ \isabound{{\isasymGamma}}\ \isabound{{\isasymphi}}\ {\isasymlongrightarrow}\ \isaconst{prf{\isacharunderscore}{\kern0pt}derives{\isachardot}{\kern0pt}entails}\ {\isacharparenleft}{\kern0pt}\isaconst{sri{\isacharunderscore}{\kern0pt}host{\isachardot}{\kern0pt}sri{\isacharunderscore}{\kern0pt}derives}\ {\isacharbraceleft}{\kern0pt}{\isadigit{1}}{\isadigit{0}}{\isacharcomma}{\kern0pt}\ {\isadigit{1}}{\isadigit{1}}{\isacharbraceright}{\kern0pt}\ \isaconst{lvnAr}\ {\isacharparenleft}{\kern0pt}\isaconst{lvgAnte}\ \isaconst{sri{\isacharunderscore}{\kern0pt}cnfR}\ {\isacharparenleft}{\kern0pt}\isaconst{lvgKU}\ \isaconst{sri{\isacharunderscore}{\kern0pt}cnfR}{\isacharparenright}{\kern0pt}\ {\isacharparenleft}{\kern0pt}\isaconst{lvgKH}\ \isaconst{sri{\isacharunderscore}{\kern0pt}cnfR}{\isacharparenright}{\kern0pt}{\isacharparenright}{\kern0pt}\ {\isacharparenleft}{\kern0pt}\isaconst{sri{\isacharunderscore}{\kern0pt}tab{\isachardot}{\kern0pt}sgf{\isacharunderscore}{\kern0pt}gfix}\ {\isacharbraceleft}{\kern0pt}{\isadigit{1}}{\isadigit{0}}{\isacharcomma}{\kern0pt}\ {\isadigit{1}}{\isadigit{1}}{\isacharbraceright}{\kern0pt}\ \isaconst{lvnAr}{\isacharparenright}{\kern0pt}\ {\isacharparenleft}{\kern0pt}\isaconst{lvgB}\ \isaconst{sri{\isacharunderscore}{\kern0pt}cnfR}\ {\isacharparenleft}{\kern0pt}\isaconst{veb{\isacharunderscore}{\kern0pt}code}\ {\isacharparenleft}{\kern0pt}\isaconst{VPhi}\ \isaconst{VZ}\ {\isacharparenleft}{\kern0pt}\isaconst{vfin}\ {\isadigit{1}}{\isacharparenright}{\kern0pt}\ {\isacharparenleft}{\kern0pt}\isaconst{vfin}\ {\isadigit{1}}{\isacharparenright}{\kern0pt}{\isacharparenright}{\kern0pt}{\isacharparenright}{\kern0pt}{\isacharparenright}{\kern0pt}{\isacharparenright}{\kern0pt}\ \isabound{{\isasymGamma}}\ \isabound{{\isasymphi}}{\isacharparenright}{\kern0pt}\ {\isasymand}\ \isaconst{prf{\isacharunderscore}{\kern0pt}derives{\isachardot}{\kern0pt}entails}\ {\isacharparenleft}{\kern0pt}\isaconst{sri{\isacharunderscore}{\kern0pt}host{\isachardot}{\kern0pt}sri{\isacharunderscore}{\kern0pt}derives}\ {\isacharbraceleft}{\kern0pt}{\isadigit{1}}{\isadigit{0}}{\isacharcomma}{\kern0pt}\ {\isadigit{1}}{\isadigit{1}}{\isacharbraceright}{\kern0pt}\ \isaconst{lvnAr}\ {\isacharparenleft}{\kern0pt}\isaconst{lvgAnte}\ \isaconst{sri{\isacharunderscore}{\kern0pt}cnfR}\ {\isacharparenleft}{\kern0pt}\isaconst{lvgKU}\ \isaconst{sri{\isacharunderscore}{\kern0pt}cnfR}{\isacharparenright}{\kern0pt}\ {\isacharparenleft}{\kern0pt}\isaconst{lvgKH}\ \isaconst{sri{\isacharunderscore}{\kern0pt}cnfR}{\isacharparenright}{\kern0pt}{\isacharparenright}{\kern0pt}\ {\isacharparenleft}{\kern0pt}\isaconst{sri{\isacharunderscore}{\kern0pt}tab{\isachardot}{\kern0pt}sgf{\isacharunderscore}{\kern0pt}gfix}\ {\isacharbraceleft}{\kern0pt}{\isadigit{1}}{\isadigit{0}}{\isacharcomma}{\kern0pt}\ {\isadigit{1}}{\isadigit{1}}{\isacharbraceright}{\kern0pt}\ \isaconst{lvnAr}{\isacharparenright}{\kern0pt}\ {\isacharparenleft}{\kern0pt}\isaconst{lvgB}\ \isaconst{sri{\isacharunderscore}{\kern0pt}cnfR}\ {\isacharparenleft}{\kern0pt}\isaconst{veb{\isacharunderscore}{\kern0pt}code}\ {\isacharparenleft}{\kern0pt}\isaconst{VPhi}\ \isaconst{VZ}\ {\isacharparenleft}{\kern0pt}\isaconst{vfin}\ {\isadigit{1}}{\isacharparenright}{\kern0pt}\ {\isacharparenleft}{\kern0pt}\isaconst{vfin}\ {\isadigit{1}}{\isacharparenright}{\kern0pt}{\isacharparenright}{\kern0pt}{\isacharparenright}{\kern0pt}{\isacharparenright}{\kern0pt}{\isacharparenright}{\kern0pt}\ {\isasymemptyset}\ {\isacharparenleft}{\kern0pt}\isaconst{lvgCon}\ \isaconst{sri{\isacharunderscore}{\kern0pt}cnfR}\ {\isacharparenleft}{\kern0pt}\isaconst{veb{\isacharunderscore}{\kern0pt}code}\ {\isacharparenleft}{\kern0pt}\isaconst{VPhi}\ \isaconst{VZ}\ {\isacharparenleft}{\kern0pt}\isaconst{vfin}\ {\isadigit{1}}{\isacharparenright}{\kern0pt}\ \isaconst{VZ}{\isacharparenright}{\kern0pt}{\isacharparenright}{\kern0pt}{\isacharparenright}{\kern0pt}\ {\isasymand}\ {\isasymnot}\ \isaconst{prf{\isacharunderscore}{\kern0pt}derives{\isachardot}{\kern0pt}entails}\ {\isacharparenleft}{\kern0pt}\isaconst{sri{\isacharunderscore}{\kern0pt}host{\isachardot}{\kern0pt}sri{\isacharunderscore}{\kern0pt}derives}\ {\isacharbraceleft}{\kern0pt}{\isadigit{1}}{\isadigit{0}}{\isacharcomma}{\kern0pt}\ {\isadigit{1}}{\isadigit{1}}{\isacharbraceright}{\kern0pt}\ \isaconst{lvnAr}\ {\isacharparenleft}{\kern0pt}\isaconst{lvgAnte}\ \isaconst{sri{\isacharunderscore}{\kern0pt}cnfR}\ {\isacharparenleft}{\kern0pt}\isaconst{lvgKU}\ \isaconst{sri{\isacharunderscore}{\kern0pt}cnfR}{\isacharparenright}{\kern0pt}\ {\isacharparenleft}{\kern0pt}\isaconst{lvgKH}\ \isaconst{sri{\isacharunderscore}{\kern0pt}cnfR}{\isacharparenright}{\kern0pt}{\isacharparenright}{\kern0pt}\ {\isacharparenleft}{\kern0pt}\isaconst{sri{\isacharunderscore}{\kern0pt}tab{\isachardot}{\kern0pt}sgf{\isacharunderscore}{\kern0pt}gfix}\ {\isacharbraceleft}{\kern0pt}{\isadigit{1}}{\isadigit{0}}{\isacharcomma}{\kern0pt}\ {\isadigit{1}}{\isadigit{1}}{\isacharbraceright}{\kern0pt}\ \isaconst{lvnAr}{\isacharparenright}{\kern0pt}\ {\isacharparenleft}{\kern0pt}\isaconst{lvgB}\ \isaconst{sri{\isacharunderscore}{\kern0pt}cnfR}\ {\isacharparenleft}{\kern0pt}\isaconst{veb{\isacharunderscore}{\kern0pt}code}\ {\isacharparenleft}{\kern0pt}\isaconst{VPhi}\ \isaconst{VZ}\ {\isacharparenleft}{\kern0pt}\isaconst{vfin}\ {\isadigit{1}}{\isacharparenright}{\kern0pt}\ \isaconst{VZ}{\isacharparenright}{\kern0pt}{\isacharparenright}{\kern0pt}{\isacharparenright}{\kern0pt}{\isacharparenright}{\kern0pt}\ {\isasymemptyset}\ {\isacharparenleft}{\kern0pt}\isaconst{lvgCon}\ \isaconst{sri{\isacharunderscore}{\kern0pt}cnfR}\ {\isacharparenleft}{\kern0pt}\isaconst{veb{\isacharunderscore}{\kern0pt}code}\ {\isacharparenleft}{\kern0pt}\isaconst{VPhi}\ \isaconst{VZ}\ {\isacharparenleft}{\kern0pt}\isaconst{vfin}\ {\isadigit{1}}{\isacharparenright}{\kern0pt}\ \isaconst{VZ}{\isacharparenright}{\kern0pt}{\isacharparenright}{\kern0pt}{\isacharparenright}{\kern0pt}}%
}%
\SNIP{SIGA-Paper-Statements:thm:lcd-proper-om-om1-set-0}{%
\isakeywordONE{thm}\isamarkupfalse%
\ lcd{\isacharunderscore}{\kern0pt}proper{\isacharunderscore}{\kern0pt}om{\isacharunderscore}{\kern0pt}om{\isadigit{1}}{\isacharunderscore}{\kern0pt}set%
\isanewline%
}%
\SNIP{SIGA-Paper-Statements:thm:lcd-proper-om-om1-set-1}{%
\isa{{\isacharbraceleft}{\kern0pt}\isabound{{\isasymphi}}{\isachardot}{\kern0pt}\ \isaconst{prf{\isacharunderscore}{\kern0pt}derives{\isachardot}{\kern0pt}entails}\ {\isacharparenleft}{\kern0pt}\isaconst{sri{\isacharunderscore}{\kern0pt}host{\isachardot}{\kern0pt}sri{\isacharunderscore}{\kern0pt}derives}\ {\isacharbraceleft}{\kern0pt}{\isadigit{1}}{\isadigit{0}}{\isacharcomma}{\kern0pt}\ {\isadigit{1}}{\isadigit{1}}{\isacharbraceright}{\kern0pt}\ \isaconst{lvnAr}\ {\isacharparenleft}{\kern0pt}\isaconst{lvgAnte}\ \isaconst{sri{\isacharunderscore}{\kern0pt}cnfR}\ {\isacharparenleft}{\kern0pt}\isaconst{lvgKU}\ \isaconst{sri{\isacharunderscore}{\kern0pt}cnfR}{\isacharparenright}{\kern0pt}\ {\isacharparenleft}{\kern0pt}\isaconst{lvgKH}\ \isaconst{sri{\isacharunderscore}{\kern0pt}cnfR}{\isacharparenright}{\kern0pt}{\isacharparenright}{\kern0pt}\ {\isacharparenleft}{\kern0pt}\isaconst{sri{\isacharunderscore}{\kern0pt}tab{\isachardot}{\kern0pt}sgf{\isacharunderscore}{\kern0pt}gfix}\ {\isacharbraceleft}{\kern0pt}{\isadigit{1}}{\isadigit{0}}{\isacharcomma}{\kern0pt}\ {\isadigit{1}}{\isadigit{1}}{\isacharbraceright}{\kern0pt}\ \isaconst{lvnAr}{\isacharparenright}{\kern0pt}\ {\isacharparenleft}{\kern0pt}\isaconst{lvgB}\ \isaconst{sri{\isacharunderscore}{\kern0pt}cnfR}\ {\isacharparenleft}{\kern0pt}\isaconst{veb{\isacharunderscore}{\kern0pt}code}\ {\isacharparenleft}{\kern0pt}\isaconst{VPhi}\ \isaconst{VZ}\ {\isacharparenleft}{\kern0pt}\isaconst{vfin}\ {\isadigit{1}}{\isacharparenright}{\kern0pt}\ \isaconst{VZ}{\isacharparenright}{\kern0pt}{\isacharparenright}{\kern0pt}{\isacharparenright}{\kern0pt}{\isacharparenright}{\kern0pt}\ {\isasymemptyset}\ \isabound{{\isasymphi}}{\isacharbraceright}{\kern0pt}\ {\isasymsubset}\ {\isacharbraceleft}{\kern0pt}\isabound{{\isasymphi}}{\isachardot}{\kern0pt}\ \isaconst{prf{\isacharunderscore}{\kern0pt}derives{\isachardot}{\kern0pt}entails}\ {\isacharparenleft}{\kern0pt}\isaconst{sri{\isacharunderscore}{\kern0pt}host{\isachardot}{\kern0pt}sri{\isacharunderscore}{\kern0pt}derives}\ {\isacharbraceleft}{\kern0pt}{\isadigit{1}}{\isadigit{0}}{\isacharcomma}{\kern0pt}\ {\isadigit{1}}{\isadigit{1}}{\isacharbraceright}{\kern0pt}\ \isaconst{lvnAr}\ {\isacharparenleft}{\kern0pt}\isaconst{lvgAnte}\ \isaconst{sri{\isacharunderscore}{\kern0pt}cnfR}\ {\isacharparenleft}{\kern0pt}\isaconst{lvgKU}\ \isaconst{sri{\isacharunderscore}{\kern0pt}cnfR}{\isacharparenright}{\kern0pt}\ {\isacharparenleft}{\kern0pt}\isaconst{lvgKH}\ \isaconst{sri{\isacharunderscore}{\kern0pt}cnfR}{\isacharparenright}{\kern0pt}{\isacharparenright}{\kern0pt}\ {\isacharparenleft}{\kern0pt}\isaconst{sri{\isacharunderscore}{\kern0pt}tab{\isachardot}{\kern0pt}sgf{\isacharunderscore}{\kern0pt}gfix}\ {\isacharbraceleft}{\kern0pt}{\isadigit{1}}{\isadigit{0}}{\isacharcomma}{\kern0pt}\ {\isadigit{1}}{\isadigit{1}}{\isacharbraceright}{\kern0pt}\ \isaconst{lvnAr}{\isacharparenright}{\kern0pt}\ {\isacharparenleft}{\kern0pt}\isaconst{lvgB}\ \isaconst{sri{\isacharunderscore}{\kern0pt}cnfR}\ {\isacharparenleft}{\kern0pt}\isaconst{veb{\isacharunderscore}{\kern0pt}code}\ {\isacharparenleft}{\kern0pt}\isaconst{VPhi}\ \isaconst{VZ}\ {\isacharparenleft}{\kern0pt}\isaconst{vfin}\ {\isadigit{1}}{\isacharparenright}{\kern0pt}\ {\isacharparenleft}{\kern0pt}\isaconst{vfin}\ {\isadigit{1}}{\isacharparenright}{\kern0pt}{\isacharparenright}{\kern0pt}{\isacharparenright}{\kern0pt}{\isacharparenright}{\kern0pt}{\isacharparenright}{\kern0pt}\ {\isasymemptyset}\ \isabound{{\isasymphi}}{\isacharbraceright}{\kern0pt}}%
}%
\SNIP{SIGA-Paper-Statements:context:sri-sound+8-0}{%
\isakeywordONE{context}\isamarkupfalse%
\ sri{\isacharunderscore}{\kern0pt}sound%
}%
\SNIP{SIGA-Paper-Statements:thm:sri-ri-not-refuted+1-0}{%
\isakeywordONE{thm}\isamarkupfalse%
\ sri{\isacharunderscore}{\kern0pt}ri{\isacharunderscore}{\kern0pt}not{\isacharunderscore}{\kern0pt}refuted%
\isanewline%
}%
\SNIP{SIGA-Paper-Statements:thm:sri-ri-not-refuted+1-1}{%
\isa{{\isasymlbrakk}\isaconst{sri{\isacharunderscore}{\kern0pt}sound}\ \isavar{slt}\ \isavar{sR}\ \isavar{E}\ \isavar{ar}\ \isavar{lv}\ \isavar{ante}\ \isavar{X}{\isacharsemicolon}{\kern0pt}\ \isavar{k}\ {\isasymin}\ \isavar{E}{\isasymrbrakk}\ {\isasymLongrightarrow}\ {\isasymnot}\ \isaconst{prf{\isacharunderscore}{\kern0pt}derives{\isachardot}{\kern0pt}entails}\ {\isacharparenleft}{\kern0pt}\isaconst{sri{\isacharunderscore}{\kern0pt}host{\isachardot}{\kern0pt}sri{\isacharunderscore}{\kern0pt}derives}\ \isavar{E}\ \isavar{ar}\ \isavar{ante}\ \isavar{X}\ {\isacharparenleft}{\kern0pt}{\isasymlambda}{\isacharunderscore}{\kern0pt}\ {\isacharunderscore}{\kern0pt}{\isachardot}{\kern0pt}\ {\isacharbrackleft}{\kern0pt}{\isacharbrackright}{\kern0pt}{\isacharparenright}{\kern0pt}{\isacharparenright}{\kern0pt}\ {\isasymemptyset}\ {\isacharparenleft}{\kern0pt}\isactrlbold {\isasymnot}\isaconst{sri{\isacharunderscore}{\kern0pt}F}\ \isavar{k}\ \isavar{ts}\ \isavar{b}{\isacharparenright}{\kern0pt}}%
}%
\SNIP{SIGA-Paper-Statements:context:gcalc-sig+1-0}{%
\isakeywordONE{context}\isamarkupfalse%
\ gcalc{\isacharunderscore}{\kern0pt}sig%
}%
\SNIP{SIGA-Paper-Statements:thm:ir-impI-bool+1-0}{%
\isakeywordONE{thm}\isamarkupfalse%
\ ir{\isacharunderscore}{\kern0pt}impI{\isacharunderscore}{\kern0pt}bool%
\isanewline%
}%
\SNIP{SIGA-Paper-Statements:thm:ir-impI-bool+1-1}{%
\isa{{\isasymlbrakk}\isaconst{gcalc{\isacharunderscore}{\kern0pt}sig}\ \isavar{W}\ \isavar{HS}\ \isavar{ent}{\isacharsemicolon}{\kern0pt}\ \isavar{ent}\ \isavar{{\isasymGamma}}\ {\isacharparenleft}{\kern0pt}\isavar{a}\ \isactrlbold B{\isacharparenright}{\kern0pt}{\isacharsemicolon}{\kern0pt}\ \isavar{ent}\ {\isacharparenleft}{\kern0pt}\isavar{a}\ {\isasymtriangleright}\ \isavar{{\isasymGamma}}{\isacharparenright}{\kern0pt}\ \isavar{c}{\isasymrbrakk}\ {\isasymLongrightarrow}\ \isavar{ent}\ \isavar{{\isasymGamma}}\ {\isacharparenleft}{\kern0pt}\isavar{a}\ \isactrlbold {\isasymlongrightarrow}\ \isavar{c}{\isacharparenright}{\kern0pt}}%
}%
\SNIP{SIGA-Paper-Statements:context:gcalc-sig-beta+1-0}{%
\isakeywordONE{context}\isamarkupfalse%
\ gcalc{\isacharunderscore}{\kern0pt}sig{\isacharunderscore}{\kern0pt}beta%
}%
\SNIP{SIGA-Paper-Statements:thm:sgv-wpI-allW+1-0}{%
\isakeywordONE{thm}\isamarkupfalse%
\ sgv{\isacharunderscore}{\kern0pt}wpI{\isacharunderscore}{\kern0pt}allW%
\isanewline%
}%
\SNIP{SIGA-Paper-Statements:thm:sgv-wpI-allW+1-1}{%
\isa{{\isasymlbrakk}\isaconst{gcalc{\isacharunderscore}{\kern0pt}sig{\isacharunderscore}{\kern0pt}beta}\ \isavar{W}\ \isavar{HS}\ \isavar{ent}{\isacharsemicolon}{\kern0pt}\ \isaconst{wfcW}\ \isavar{W}\ \isavar{{\isasymGamma}}{\isacharsemicolon}{\kern0pt}\ {\isasymAnd}\isabound{{\isasymDelta}}\ \isabound{j}{\isachardot}{\kern0pt}\ {\isasymlbrakk}\isaconst{wfcW}\ \isavar{W}\ \isabound{{\isasymDelta}}{\isacharsemicolon}{\kern0pt}\ {\isasymAnd}\isabound{{\isasymphi}}{\isachardot}{\kern0pt}\ \isavar{ent}\ \isavar{{\isasymGamma}}\ \isabound{{\isasymphi}}\ {\isasymLongrightarrow}\ \isavar{ent}\ \isabound{{\isasymDelta}}\ \isabound{{\isasymphi}}{\isacharsemicolon}{\kern0pt}\ \isaconst{wft}\ \isabound{j}{\isacharsemicolon}{\kern0pt}\ \isavar{ent}\ \isabound{{\isasymDelta}}\ {\isacharparenleft}{\kern0pt}\isabound{j}\ \isactrlbold N{\isacharparenright}{\kern0pt}{\isasymrbrakk}\ {\isasymLongrightarrow}\ \isavar{ent}\ \isabound{{\isasymDelta}}\ {\isacharparenleft}{\kern0pt}\isaconst{bsub}\ \isabound{j}\ \isavar{b}{\isacharparenright}{\kern0pt}{\isasymrbrakk}\ {\isasymLongrightarrow}\ \isavar{ent}\ \isavar{{\isasymGamma}}\ {\isacharparenleft}{\kern0pt}\isactrlbold A\ \isactrlbold {\isasymcdot}\ {\isacharparenleft}{\kern0pt}\isactrlbold {\isasymlambda}\isavar{b}{\isacharparenright}{\kern0pt}{\isacharparenright}{\kern0pt}}%
}%
\SNIP{SIGA-Paper-Statements:context:c3x-tr+3-0}{%
\isakeywordONE{context}\isamarkupfalse%
\ c{\isadigit{3}}x{\isacharunderscore}{\kern0pt}tr%
}%
\SNIP{SIGA-Paper-Statements:thm:tc0-found+1-0}{%
\isakeywordONE{thm}\isamarkupfalse%
\ tc{\isadigit{0}}{\isacharunderscore}{\kern0pt}found%
\isanewline%
}%
\SNIP{SIGA-Paper-Statements:thm:tc0-found+1-1}{%
\isa{{\isasymlbrakk}\isaconst{c{\isadigit{3}}x{\isacharunderscore}{\kern0pt}tr}\ \isavar{slt}\ \isavar{sR}\ \isavar{E}\ \isavar{ar}\ \isavar{lv}\ \isavar{ante}\ \isavar{Phi}{\isacharsemicolon}{\kern0pt}\ {\isadigit{1}}{\isadigit{0}}\ {\isasymin}\ \isavar{E}{\isacharsemicolon}{\kern0pt}\ \isavar{ar}\ {\isadigit{1}}{\isadigit{0}}\ {\isacharequal}{\kern0pt}\ {\isadigit{2}}{\isacharsemicolon}{\kern0pt}\ {\isasymAnd}\isabound{ts}{\isachardot}{\kern0pt}\ \isavar{bnd}\ {\isadigit{1}}{\isadigit{0}}\ \isabound{ts}\ {\isacharequal}{\kern0pt}\ {\isacharbrackleft}{\kern0pt}{\isacharbrackright}{\kern0pt}{\isacharsemicolon}{\kern0pt}\ \isaconst{wfcW}\ {\isacharparenleft}{\kern0pt}\isaconst{wftx}\ \isavar{E}{\isacharparenright}{\kern0pt}\ \isavar{{\isasymGamma}}{\isacharsemicolon}{\kern0pt}\ \isaconst{wft}\ \isavar{u}{\isacharsemicolon}{\kern0pt}\ \isaconst{wft}\ \isavar{c}{\isacharsemicolon}{\kern0pt}\ \isaconst{prf{\isacharunderscore}{\kern0pt}derives{\isachardot}{\kern0pt}entails}\ {\isacharparenleft}{\kern0pt}\isaconst{sri{\isacharunderscore}{\kern0pt}host{\isachardot}{\kern0pt}sri{\isacharunderscore}{\kern0pt}derives}\ \isavar{E}\ \isavar{ar}\ \isavar{ante}\ {\isacharparenleft}{\kern0pt}\isaconst{sri{\isacharunderscore}{\kern0pt}tab{\isachardot}{\kern0pt}sgf{\isacharunderscore}{\kern0pt}gfix}\ \isavar{E}\ \isavar{ar}{\isacharparenright}{\kern0pt}\ \isavar{bnd}{\isacharparenright}{\kern0pt}\ \isavar{{\isasymGamma}}\ {\isacharparenleft}{\kern0pt}\isaconst{tc{\isadigit{0}}{\isacharunderscore}{\kern0pt}Set}\ {\isacharparenleft}{\kern0pt}\isaconst{tc{\isadigit{0}}{\isacharunderscore}{\kern0pt}tc}\ \isavar{u}\ \isavar{c}{\isacharparenright}{\kern0pt}{\isacharparenright}{\kern0pt}{\isacharsemicolon}{\kern0pt}\ \isaconst{prf{\isacharunderscore}{\kern0pt}derives{\isachardot}{\kern0pt}entails}\ {\isacharparenleft}{\kern0pt}\isaconst{sri{\isacharunderscore}{\kern0pt}host{\isachardot}{\kern0pt}sri{\isacharunderscore}{\kern0pt}derives}\ \isavar{E}\ \isavar{ar}\ \isavar{ante}\ {\isacharparenleft}{\kern0pt}\isaconst{sri{\isacharunderscore}{\kern0pt}tab{\isachardot}{\kern0pt}sgf{\isacharunderscore}{\kern0pt}gfix}\ \isavar{E}\ \isavar{ar}{\isacharparenright}{\kern0pt}\ \isavar{bnd}{\isacharparenright}{\kern0pt}\ \isavar{{\isasymGamma}}\ {\isacharparenleft}{\kern0pt}\isavar{u}\ \isactrlbold N{\isacharparenright}{\kern0pt}{\isacharsemicolon}{\kern0pt}\ \isaconst{prf{\isacharunderscore}{\kern0pt}derives{\isachardot}{\kern0pt}entails}\ {\isacharparenleft}{\kern0pt}\isaconst{sri{\isacharunderscore}{\kern0pt}host{\isachardot}{\kern0pt}sri{\isacharunderscore}{\kern0pt}derives}\ \isavar{E}\ \isavar{ar}\ \isavar{ante}\ {\isacharparenleft}{\kern0pt}\isaconst{sri{\isacharunderscore}{\kern0pt}tab{\isachardot}{\kern0pt}sgf{\isacharunderscore}{\kern0pt}gfix}\ \isavar{E}\ \isavar{ar}{\isacharparenright}{\kern0pt}\ \isavar{bnd}{\isacharparenright}{\kern0pt}\ \isavar{{\isasymGamma}}\ {\isacharparenleft}{\kern0pt}\isavar{c}\ \isactrlbold N{\isacharparenright}{\kern0pt}{\isasymrbrakk}\ {\isasymLongrightarrow}\ \isaconst{prf{\isacharunderscore}{\kern0pt}derives{\isachardot}{\kern0pt}entails}\ {\isacharparenleft}{\kern0pt}\isaconst{sri{\isacharunderscore}{\kern0pt}host{\isachardot}{\kern0pt}sri{\isacharunderscore}{\kern0pt}derives}\ \isavar{E}\ \isavar{ar}\ \isavar{ante}\ {\isacharparenleft}{\kern0pt}\isaconst{sri{\isacharunderscore}{\kern0pt}tab{\isachardot}{\kern0pt}sgf{\isacharunderscore}{\kern0pt}gfix}\ \isavar{E}\ \isavar{ar}{\isacharparenright}{\kern0pt}\ \isavar{bnd}{\isacharparenright}{\kern0pt}\ \isavar{{\isasymGamma}}\ {\isacharparenleft}{\kern0pt}\isaconst{sri{\isacharunderscore}{\kern0pt}F}\ {\isadigit{1}}{\isadigit{0}}\ {\isacharbrackleft}{\kern0pt}\isavar{u}{\isacharcomma}{\kern0pt}\ \isaconst{tc{\isadigit{0}}{\isacharunderscore}{\kern0pt}W}\ \isavar{c}\ {\isacharparenleft}{\kern0pt}\isaconst{tc{\isadigit{0}}{\isacharunderscore}{\kern0pt}tc}\ \isavar{u}\ \isavar{c}{\isacharparenright}{\kern0pt}{\isacharbrackright}{\kern0pt}\ \isaconst{tc{\isadigit{0}}{\isacharunderscore}{\kern0pt}bot}{\isacharparenright}{\kern0pt}}%
}%
\SNIP{SIGA-Paper-Statements:thm:tc0-Set-intro+1-0}{%
\isakeywordONE{thm}\isamarkupfalse%
\ tc{\isadigit{0}}{\isacharunderscore}{\kern0pt}Set{\isacharunderscore}{\kern0pt}intro%
\isanewline%
}%
\SNIP{SIGA-Paper-Statements:thm:tc0-Set-intro+1-1}{%
\isa{{\isasymlbrakk}\isaconst{c{\isadigit{3}}x{\isacharunderscore}{\kern0pt}tr}\ \isavar{slt}\ \isavar{sR}\ \isavar{E}\ \isavar{ar}\ \isavar{lv}\ \isavar{ante}\ \isavar{Phi}{\isacharsemicolon}{\kern0pt}\ {\isadigit{1}}{\isadigit{0}}\ {\isasymin}\ \isavar{E}{\isacharsemicolon}{\kern0pt}\ \isavar{ar}\ {\isadigit{1}}{\isadigit{0}}\ {\isacharequal}{\kern0pt}\ {\isadigit{2}}{\isacharsemicolon}{\kern0pt}\ {\isasymAnd}\isabound{ts}{\isachardot}{\kern0pt}\ \isavar{bnd}\ {\isadigit{1}}{\isadigit{0}}\ \isabound{ts}\ {\isacharequal}{\kern0pt}\ {\isacharbrackleft}{\kern0pt}{\isacharbrackright}{\kern0pt}{\isacharsemicolon}{\kern0pt}\ \isaconst{wfcW}\ {\isacharparenleft}{\kern0pt}\isaconst{wftx}\ \isavar{E}{\isacharparenright}{\kern0pt}\ \isavar{{\isasymGamma}}{\isacharsemicolon}{\kern0pt}\ \isaconst{wft}\ \isavar{u}{\isacharsemicolon}{\kern0pt}\ \isaconst{wft}\ \isavar{c}{\isacharsemicolon}{\kern0pt}\ \isaconst{prf{\isacharunderscore}{\kern0pt}derives{\isachardot}{\kern0pt}entails}\ {\isacharparenleft}{\kern0pt}\isaconst{sri{\isacharunderscore}{\kern0pt}host{\isachardot}{\kern0pt}sri{\isacharunderscore}{\kern0pt}derives}\ \isavar{E}\ \isavar{ar}\ \isavar{ante}\ {\isacharparenleft}{\kern0pt}\isaconst{sri{\isacharunderscore}{\kern0pt}tab{\isachardot}{\kern0pt}sgf{\isacharunderscore}{\kern0pt}gfix}\ \isavar{E}\ \isavar{ar}{\isacharparenright}{\kern0pt}\ \isavar{bnd}{\isacharparenright}{\kern0pt}\ \isavar{{\isasymGamma}}\ {\isacharparenleft}{\kern0pt}\isavar{u}\ \isactrlbold N{\isacharparenright}{\kern0pt}{\isacharsemicolon}{\kern0pt}\ \isaconst{prf{\isacharunderscore}{\kern0pt}derives{\isachardot}{\kern0pt}entails}\ {\isacharparenleft}{\kern0pt}\isaconst{sri{\isacharunderscore}{\kern0pt}host{\isachardot}{\kern0pt}sri{\isacharunderscore}{\kern0pt}derives}\ \isavar{E}\ \isavar{ar}\ \isavar{ante}\ {\isacharparenleft}{\kern0pt}\isaconst{sri{\isacharunderscore}{\kern0pt}tab{\isachardot}{\kern0pt}sgf{\isacharunderscore}{\kern0pt}gfix}\ \isavar{E}\ \isavar{ar}{\isacharparenright}{\kern0pt}\ \isavar{bnd}{\isacharparenright}{\kern0pt}\ \isavar{{\isasymGamma}}\ {\isacharparenleft}{\kern0pt}\isavar{c}\ \isactrlbold N{\isacharparenright}{\kern0pt}{\isacharsemicolon}{\kern0pt}\ {\isasymAnd}\isabound{{\isasymDelta}}\ \isabound{y}{\isachardot}{\kern0pt}\ {\isasymlbrakk}\isaconst{wfcW}\ {\isacharparenleft}{\kern0pt}\isaconst{wftx}\ \isavar{E}{\isacharparenright}{\kern0pt}\ \isabound{{\isasymDelta}}{\isacharsemicolon}{\kern0pt}\ {\isasymAnd}\isabound{{\isasymphi}}{\isachardot}{\kern0pt}\ \isaconst{prf{\isacharunderscore}{\kern0pt}derives{\isachardot}{\kern0pt}entails}\ {\isacharparenleft}{\kern0pt}\isaconst{sri{\isacharunderscore}{\kern0pt}host{\isachardot}{\kern0pt}sri{\isacharunderscore}{\kern0pt}derives}\ \isavar{E}\ \isavar{ar}\ \isavar{ante}\ {\isacharparenleft}{\kern0pt}\isaconst{sri{\isacharunderscore}{\kern0pt}tab{\isachardot}{\kern0pt}sgf{\isacharunderscore}{\kern0pt}gfix}\ \isavar{E}\ \isavar{ar}{\isacharparenright}{\kern0pt}\ \isavar{bnd}{\isacharparenright}{\kern0pt}\ \isavar{{\isasymGamma}}\ \isabound{{\isasymphi}}\ {\isasymLongrightarrow}\ \isaconst{prf{\isacharunderscore}{\kern0pt}derives{\isachardot}{\kern0pt}entails}\ {\isacharparenleft}{\kern0pt}\isaconst{sri{\isacharunderscore}{\kern0pt}host{\isachardot}{\kern0pt}sri{\isacharunderscore}{\kern0pt}derives}\ \isavar{E}\ \isavar{ar}\ \isavar{ante}\ {\isacharparenleft}{\kern0pt}\isaconst{sri{\isacharunderscore}{\kern0pt}tab{\isachardot}{\kern0pt}sgf{\isacharunderscore}{\kern0pt}gfix}\ \isavar{E}\ \isavar{ar}{\isacharparenright}{\kern0pt}\ \isavar{bnd}{\isacharparenright}{\kern0pt}\ \isabound{{\isasymDelta}}\ \isabound{{\isasymphi}}{\isacharsemicolon}{\kern0pt}\ \isaconst{wft}\ \isabound{y}{\isacharsemicolon}{\kern0pt}\ \isaconst{prf{\isacharunderscore}{\kern0pt}derives{\isachardot}{\kern0pt}entails}\ {\isacharparenleft}{\kern0pt}\isaconst{sri{\isacharunderscore}{\kern0pt}host{\isachardot}{\kern0pt}sri{\isacharunderscore}{\kern0pt}derives}\ \isavar{E}\ \isavar{ar}\ \isavar{ante}\ {\isacharparenleft}{\kern0pt}\isaconst{sri{\isacharunderscore}{\kern0pt}tab{\isachardot}{\kern0pt}sgf{\isacharunderscore}{\kern0pt}gfix}\ \isavar{E}\ \isavar{ar}{\isacharparenright}{\kern0pt}\ \isavar{bnd}{\isacharparenright}{\kern0pt}\ \isabound{{\isasymDelta}}\ {\isacharparenleft}{\kern0pt}\isabound{y}\ \isactrlbold N{\isacharparenright}{\kern0pt}{\isacharsemicolon}{\kern0pt}\ \isaconst{prf{\isacharunderscore}{\kern0pt}derives{\isachardot}{\kern0pt}entails}\ {\isacharparenleft}{\kern0pt}\isaconst{sri{\isacharunderscore}{\kern0pt}host{\isachardot}{\kern0pt}sri{\isacharunderscore}{\kern0pt}derives}\ \isavar{E}\ \isavar{ar}\ \isavar{ante}\ {\isacharparenleft}{\kern0pt}\isaconst{sri{\isacharunderscore}{\kern0pt}tab{\isachardot}{\kern0pt}sgf{\isacharunderscore}{\kern0pt}gfix}\ \isavar{E}\ \isavar{ar}{\isacharparenright}{\kern0pt}\ \isavar{bnd}{\isacharparenright}{\kern0pt}\ \isabound{{\isasymDelta}}\ {\isacharparenleft}{\kern0pt}\isavar{ante}\ {\isadigit{1}}{\isadigit{0}}\ {\isacharbrackleft}{\kern0pt}\isavar{u}{\isacharcomma}{\kern0pt}\ \isaconst{tc{\isadigit{0}}{\isacharunderscore}{\kern0pt}W}\ \isavar{c}\ \isabound{y}{\isacharbrackright}{\kern0pt}{\isacharparenright}{\kern0pt}{\isasymrbrakk}\ {\isasymLongrightarrow}\ \isaconst{prf{\isacharunderscore}{\kern0pt}derives{\isachardot}{\kern0pt}entails}\ {\isacharparenleft}{\kern0pt}\isaconst{sri{\isacharunderscore}{\kern0pt}host{\isachardot}{\kern0pt}sri{\isacharunderscore}{\kern0pt}derives}\ \isavar{E}\ \isavar{ar}\ \isavar{ante}\ {\isacharparenleft}{\kern0pt}\isaconst{sri{\isacharunderscore}{\kern0pt}tab{\isachardot}{\kern0pt}sgf{\isacharunderscore}{\kern0pt}gfix}\ \isavar{E}\ \isavar{ar}{\isacharparenright}{\kern0pt}\ \isavar{bnd}{\isacharparenright}{\kern0pt}\ \isabound{{\isasymDelta}}\ {\isacharparenleft}{\kern0pt}\isaconst{tc{\isadigit{0}}{\isacharunderscore}{\kern0pt}Set}\ \isabound{y}{\isacharparenright}{\kern0pt}{\isasymrbrakk}\ {\isasymLongrightarrow}\ \isaconst{prf{\isacharunderscore}{\kern0pt}derives{\isachardot}{\kern0pt}entails}\ {\isacharparenleft}{\kern0pt}\isaconst{sri{\isacharunderscore}{\kern0pt}host{\isachardot}{\kern0pt}sri{\isacharunderscore}{\kern0pt}derives}\ \isavar{E}\ \isavar{ar}\ \isavar{ante}\ {\isacharparenleft}{\kern0pt}\isaconst{sri{\isacharunderscore}{\kern0pt}tab{\isachardot}{\kern0pt}sgf{\isacharunderscore}{\kern0pt}gfix}\ \isavar{E}\ \isavar{ar}{\isacharparenright}{\kern0pt}\ \isavar{bnd}{\isacharparenright}{\kern0pt}\ \isavar{{\isasymGamma}}\ {\isacharparenleft}{\kern0pt}\isaconst{tc{\isadigit{0}}{\isacharunderscore}{\kern0pt}Set}\ {\isacharparenleft}{\kern0pt}\isaconst{tc{\isadigit{0}}{\isacharunderscore}{\kern0pt}tc}\ \isavar{u}\ \isavar{c}{\isacharparenright}{\kern0pt}{\isacharparenright}{\kern0pt}}%
}%
\SNIP{SIGA-Paper-Statements:thm:tc0-Set-tag+1-0}{%
\isakeywordONE{thm}\isamarkupfalse%
\ tc{\isadigit{0}}{\isacharunderscore}{\kern0pt}Set{\isacharunderscore}{\kern0pt}tag%
\isanewline%
}%
\SNIP{SIGA-Paper-Statements:thm:tc0-Set-tag+1-1}{%
\isa{{\isasymlbrakk}\isaconst{c{\isadigit{3}}x{\isacharunderscore}{\kern0pt}tr}\ \isavar{slt}\ \isavar{sR}\ \isavar{E}\ \isavar{ar}\ \isavar{lv}\ \isavar{ante}\ \isavar{Phi}{\isacharsemicolon}{\kern0pt}\ {\isadigit{1}}{\isadigit{0}}\ {\isasymin}\ \isavar{E}{\isacharsemicolon}{\kern0pt}\ \isaconst{wfcW}\ {\isacharparenleft}{\kern0pt}\isaconst{wftx}\ \isavar{E}{\isacharparenright}{\kern0pt}\ \isavar{{\isasymGamma}}{\isacharsemicolon}{\kern0pt}\ \isaconst{wft}\ \isavar{y}{\isacharsemicolon}{\kern0pt}\ \isaconst{prf{\isacharunderscore}{\kern0pt}derives{\isachardot}{\kern0pt}entails}\ {\isacharparenleft}{\kern0pt}\isaconst{sri{\isacharunderscore}{\kern0pt}host{\isachardot}{\kern0pt}sri{\isacharunderscore}{\kern0pt}derives}\ \isavar{E}\ \isavar{ar}\ \isavar{ante}\ {\isacharparenleft}{\kern0pt}\isaconst{sri{\isacharunderscore}{\kern0pt}tab{\isachardot}{\kern0pt}sgf{\isacharunderscore}{\kern0pt}gfix}\ \isavar{E}\ \isavar{ar}{\isacharparenright}{\kern0pt}\ \isavar{bnd}{\isacharparenright}{\kern0pt}\ \isavar{{\isasymGamma}}\ {\isacharparenleft}{\kern0pt}\isaconst{tc{\isadigit{0}}{\isacharunderscore}{\kern0pt}Set}\ \isavar{y}{\isacharparenright}{\kern0pt}{\isacharsemicolon}{\kern0pt}\ {\isasymAnd}\isabound{{\isasymDelta}}{\isachardot}{\kern0pt}\ \isaconst{entails}\ \isabound{{\isasymDelta}}\ {\isacharparenleft}{\kern0pt}\isavar{y}\ \isactrlbold {\isacharequal}{\kern0pt}\ \isactrlbold {\isadigit{0}}{\isacharparenright}{\kern0pt}\ {\isasymLongrightarrow}\ \isaconst{entails}\ \isabound{{\isasymDelta}}\ \isaconst{tc{\isadigit{0}}{\isacharunderscore}{\kern0pt}bot}{\isacharsemicolon}{\kern0pt}\ {\isasymAnd}\isabound{{\isasymDelta}}\ \isabound{u}\ \isabound{c}{\isachardot}{\kern0pt}\ {\isasymlbrakk}\isaconst{entails}\ \isabound{{\isasymDelta}}\ {\isacharparenleft}{\kern0pt}\isavar{y}\ \isactrlbold {\isacharequal}{\kern0pt}\ \isaconst{tc{\isadigit{0}}{\isacharunderscore}{\kern0pt}tc}\ \isabound{u}\ \isabound{c}{\isacharparenright}{\kern0pt}{\isacharsemicolon}{\kern0pt}\ \isaconst{entails}\ \isabound{{\isasymDelta}}\ {\isacharparenleft}{\kern0pt}\isabound{u}\ \isactrlbold N{\isacharparenright}{\kern0pt}{\isacharsemicolon}{\kern0pt}\ \isaconst{entails}\ \isabound{{\isasymDelta}}\ {\isacharparenleft}{\kern0pt}\isabound{c}\ \isactrlbold N{\isacharparenright}{\kern0pt}{\isasymrbrakk}\ {\isasymLongrightarrow}\ \isaconst{entails}\ \isabound{{\isasymDelta}}\ \isaconst{tc{\isadigit{0}}{\isacharunderscore}{\kern0pt}bot}{\isasymrbrakk}\ {\isasymLongrightarrow}\ \isaconst{prf{\isacharunderscore}{\kern0pt}derives{\isachardot}{\kern0pt}entails}\ {\isacharparenleft}{\kern0pt}\isaconst{sri{\isacharunderscore}{\kern0pt}host{\isachardot}{\kern0pt}sri{\isacharunderscore}{\kern0pt}derives}\ \isavar{E}\ \isavar{ar}\ \isavar{ante}\ {\isacharparenleft}{\kern0pt}\isaconst{sri{\isacharunderscore}{\kern0pt}tab{\isachardot}{\kern0pt}sgf{\isacharunderscore}{\kern0pt}gfix}\ \isavar{E}\ \isavar{ar}{\isacharparenright}{\kern0pt}\ \isavar{bnd}{\isacharparenright}{\kern0pt}\ \isavar{{\isasymGamma}}\ \isaconst{tc{\isadigit{0}}{\isacharunderscore}{\kern0pt}bot}}%
}%
\SNIP{SIGA-Paper-Statements:context:c3x-trcG+2-0}{%
\isakeywordONE{context}\isamarkupfalse%
\ c{\isadigit{3}}x{\isacharunderscore}{\kern0pt}trcG%
}%
\SNIP{SIGA-Paper-Statements:thm:tc0-walk-out+1-0}{%
\isakeywordONE{thm}\isamarkupfalse%
\ tc{\isadigit{0}}{\isacharunderscore}{\kern0pt}walk{\isacharunderscore}{\kern0pt}out%
\isanewline%
}%
\SNIP{SIGA-Paper-Statements:thm:tc0-walk-out+1-1}{%
\isa{{\isasymlbrakk}\isaconst{c{\isadigit{3}}x{\isacharunderscore}{\kern0pt}trcG}\ \isavar{slt}\ \isavar{sR}\ \isavar{E}\ \isavar{ar}\ \isavar{lv}\ \isavar{ante}\ \isavar{bnd}\ \isavar{Phi}\ \isavar{sps}{\isacharsemicolon}{\kern0pt}\ \isaconst{tc{\isadigit{0}}{\isacharunderscore}{\kern0pt}Gr}\ \isavar{K}\ \isavar{{\isasymphi}}{\isacharsemicolon}{\kern0pt}\ \isaconst{wftx}\ \isavar{E}\ \isavar{M}{\isacharsemicolon}{\kern0pt}\ {\isasymAnd}\isabound{{\isasymDelta}}\ \isabound{m}{\isachardot}{\kern0pt}\ {\isasymlbrakk}\isaconst{wfcW}\ {\isacharparenleft}{\kern0pt}\isaconst{wftx}\ \isavar{E}{\isacharparenright}{\kern0pt}\ \isabound{{\isasymDelta}}{\isacharsemicolon}{\kern0pt}\ \isaconst{c{\isadigit{3}}x{\isacharunderscore}{\kern0pt}trc{\isachardot}{\kern0pt}c{\isadigit{3}}x{\isacharunderscore}{\kern0pt}CtxExt}\ \isavar{E}\ \isavar{ar}\ \isavar{ante}\ \isavar{bnd}\ \isavar{{\isasymGamma}b}\ \isabound{{\isasymDelta}}{\isacharsemicolon}{\kern0pt}\ \isaconst{c{\isadigit{3}}x{\isacharunderscore}{\kern0pt}tr{\isachardot}{\kern0pt}c{\isadigit{3}}x{\isacharunderscore}{\kern0pt}Nw}\ \isavar{E}\ \isavar{ar}\ \isavar{ante}\ \isavar{bnd}\ \isabound{{\isasymDelta}}\ \isabound{m}{\isacharsemicolon}{\kern0pt}\ \isaconst{prf{\isacharunderscore}{\kern0pt}derives{\isachardot}{\kern0pt}entails}\ {\isacharparenleft}{\kern0pt}\isaconst{sri{\isacharunderscore}{\kern0pt}host{\isachardot}{\kern0pt}sri{\isacharunderscore}{\kern0pt}derives}\ \isavar{E}\ \isavar{ar}\ \isavar{ante}\ {\isacharparenleft}{\kern0pt}\isaconst{sri{\isacharunderscore}{\kern0pt}tab{\isachardot}{\kern0pt}sgf{\isacharunderscore}{\kern0pt}gfix}\ \isavar{E}\ \isavar{ar}{\isacharparenright}{\kern0pt}\ \isavar{bnd}{\isacharparenright}{\kern0pt}\ \isabound{{\isasymDelta}}\ {\isacharparenleft}{\kern0pt}\isaconst{bsub}\ {\isacharparenleft}{\kern0pt}\isaconst{trP}\ \isactrlbold {\isadigit{0}}\ {\isacharparenleft}{\kern0pt}\isaconst{mkAppS}\ \isavar{C}\ {\isacharparenleft}{\kern0pt}\isaconst{trNumC}\ \isabound{m}{\isacharparenright}{\kern0pt}{\isacharparenright}{\kern0pt}\ {\isacharparenleft}{\kern0pt}\isactrlbold n\isaconst{Suc}\ {\isadigit{0}}{\isacharparenright}{\kern0pt}{\isacharparenright}{\kern0pt}\ \isavar{M}{\isacharparenright}{\kern0pt}{\isasymrbrakk}\ {\isasymLongrightarrow}\ \isaconst{prf{\isacharunderscore}{\kern0pt}derives{\isachardot}{\kern0pt}entails}\ {\isacharparenleft}{\kern0pt}\isaconst{sri{\isacharunderscore}{\kern0pt}host{\isachardot}{\kern0pt}sri{\isacharunderscore}{\kern0pt}derives}\ \isavar{E}\ \isavar{ar}\ \isavar{ante}\ {\isacharparenleft}{\kern0pt}\isaconst{sri{\isacharunderscore}{\kern0pt}tab{\isachardot}{\kern0pt}sgf{\isacharunderscore}{\kern0pt}gfix}\ \isavar{E}\ \isavar{ar}{\isacharparenright}{\kern0pt}\ \isavar{bnd}{\isacharparenright}{\kern0pt}\ \isabound{{\isasymDelta}}\ {\isacharparenleft}{\kern0pt}\isavar{R}\ \isactrlbold {\isasymcdot}\ \isabound{m}{\isacharparenright}{\kern0pt}{\isacharsemicolon}{\kern0pt}\ {\isasymAnd}\isabound{{\isasymDelta}}\ \isabound{w}\ \isabound{x}\ \isabound{y}\ \isabound{P}{\isachardot}{\kern0pt}\ {\isasymlbrakk}\isaconst{wfcW}\ {\isacharparenleft}{\kern0pt}\isaconst{wftx}\ \isavar{E}{\isacharparenright}{\kern0pt}\ \isabound{{\isasymDelta}}{\isacharsemicolon}{\kern0pt}\ \isaconst{c{\isadigit{3}}x{\isacharunderscore}{\kern0pt}trc{\isachardot}{\kern0pt}c{\isadigit{3}}x{\isacharunderscore}{\kern0pt}CtxExt}\ \isavar{E}\ \isavar{ar}\ \isavar{ante}\ \isavar{bnd}\ \isavar{{\isasymGamma}b}\ \isabound{{\isasymDelta}}{\isacharsemicolon}{\kern0pt}\ \isaconst{c{\isadigit{3}}x{\isacharunderscore}{\kern0pt}tr{\isachardot}{\kern0pt}c{\isadigit{3}}x{\isacharunderscore}{\kern0pt}Nw}\ \isavar{E}\ \isavar{ar}\ \isavar{ante}\ \isavar{bnd}\ \isabound{{\isasymDelta}}\ \isabound{w}{\isacharsemicolon}{\kern0pt}\ \isaconst{c{\isadigit{3}}x{\isacharunderscore}{\kern0pt}tr{\isachardot}{\kern0pt}c{\isadigit{3}}x{\isacharunderscore}{\kern0pt}Nw}\ \isavar{E}\ \isavar{ar}\ \isavar{ante}\ \isavar{bnd}\ \isabound{{\isasymDelta}}\ \isabound{x}{\isacharsemicolon}{\kern0pt}\ \isaconst{c{\isadigit{3}}x{\isacharunderscore}{\kern0pt}tr{\isachardot}{\kern0pt}c{\isadigit{3}}x{\isacharunderscore}{\kern0pt}Nw}\ \isavar{E}\ \isavar{ar}\ \isavar{ante}\ \isavar{bnd}\ \isabound{{\isasymDelta}}\ \isabound{y}{\isacharsemicolon}{\kern0pt}\ \isaconst{wftx}\ \isavar{E}\ \isabound{P}{\isacharsemicolon}{\kern0pt}\ {\isasymAnd}\isabound{{\isasymTheta}}\ \isabound{v}{\isachardot}{\kern0pt}\ {\isasymlbrakk}\isaconst{wfcW}\ {\isacharparenleft}{\kern0pt}\isaconst{wftx}\ \isavar{E}{\isacharparenright}{\kern0pt}\ \isabound{{\isasymTheta}}{\isacharsemicolon}{\kern0pt}\ {\isasymAnd}\isabound{{\isasymphi}}{\isachardot}{\kern0pt}\ \isaconst{prf{\isacharunderscore}{\kern0pt}derives{\isachardot}{\kern0pt}entails}\ {\isacharparenleft}{\kern0pt}\isaconst{sri{\isacharunderscore}{\kern0pt}host{\isachardot}{\kern0pt}sri{\isacharunderscore}{\kern0pt}derives}\ \isavar{E}\ \isavar{ar}\ \isavar{ante}\ {\isacharparenleft}{\kern0pt}\isaconst{sri{\isacharunderscore}{\kern0pt}tab{\isachardot}{\kern0pt}sgf{\isacharunderscore}{\kern0pt}gfix}\ \isavar{E}\ \isavar{ar}{\isacharparenright}{\kern0pt}\ \isavar{bnd}{\isacharparenright}{\kern0pt}\ \isabound{{\isasymDelta}}\ \isabound{{\isasymphi}}\ {\isasymLongrightarrow}\ \isaconst{prf{\isacharunderscore}{\kern0pt}derives{\isachardot}{\kern0pt}entails}\ {\isacharparenleft}{\kern0pt}\isaconst{sri{\isacharunderscore}{\kern0pt}host{\isachardot}{\kern0pt}sri{\isacharunderscore}{\kern0pt}derives}\ \isavar{E}\ \isavar{ar}\ \isavar{ante}\ {\isacharparenleft}{\kern0pt}\isaconst{sri{\isacharunderscore}{\kern0pt}tab{\isachardot}{\kern0pt}sgf{\isacharunderscore}{\kern0pt}gfix}\ \isavar{E}\ \isavar{ar}{\isacharparenright}{\kern0pt}\ \isavar{bnd}{\isacharparenright}{\kern0pt}\ \isabound{{\isasymTheta}}\ \isabound{{\isasymphi}}{\isacharsemicolon}{\kern0pt}\ \isaconst{prf{\isacharunderscore}{\kern0pt}derives{\isachardot}{\kern0pt}entails}\ {\isacharparenleft}{\kern0pt}\isaconst{sri{\isacharunderscore}{\kern0pt}host{\isachardot}{\kern0pt}sri{\isacharunderscore}{\kern0pt}derives}\ \isavar{E}\ \isavar{ar}\ \isavar{ante}\ {\isacharparenleft}{\kern0pt}\isaconst{sri{\isacharunderscore}{\kern0pt}tab{\isachardot}{\kern0pt}sgf{\isacharunderscore}{\kern0pt}gfix}\ \isavar{E}\ \isavar{ar}{\isacharparenright}{\kern0pt}\ \isavar{bnd}{\isacharparenright}{\kern0pt}\ \isabound{{\isasymTheta}}\ {\isacharparenleft}{\kern0pt}\isabound{P}\ \isactrlbold {\isasymcdot}\ \isabound{v}{\isacharparenright}{\kern0pt}{\isasymrbrakk}\ {\isasymLongrightarrow}\ \isaconst{prf{\isacharunderscore}{\kern0pt}derives{\isachardot}{\kern0pt}entails}\ {\isacharparenleft}{\kern0pt}\isaconst{sri{\isacharunderscore}{\kern0pt}host{\isachardot}{\kern0pt}sri{\isacharunderscore}{\kern0pt}derives}\ \isavar{E}\ \isavar{ar}\ \isavar{ante}\ {\isacharparenleft}{\kern0pt}\isaconst{sri{\isacharunderscore}{\kern0pt}tab{\isachardot}{\kern0pt}sgf{\isacharunderscore}{\kern0pt}gfix}\ \isavar{E}\ \isavar{ar}{\isacharparenright}{\kern0pt}\ \isavar{bnd}{\isacharparenright}{\kern0pt}\ \isabound{{\isasymTheta}}\ {\isacharparenleft}{\kern0pt}\isaconst{trmGfix}\ \isavar{Phi}\ \isactrlbold {\isasymcdot}\ \isabound{v}{\isacharparenright}{\kern0pt}{\isacharsemicolon}{\kern0pt}\ {\isasymAnd}\isabound{{\isasymTheta}}\ \isabound{z}{\isachardot}{\kern0pt}\ {\isasymlbrakk}\isaconst{wfcW}\ {\isacharparenleft}{\kern0pt}\isaconst{wftx}\ \isavar{E}{\isacharparenright}{\kern0pt}\ \isabound{{\isasymTheta}}{\isacharsemicolon}{\kern0pt}\ {\isasymAnd}\isabound{{\isasymphi}}{\isachardot}{\kern0pt}\ \isaconst{prf{\isacharunderscore}{\kern0pt}derives{\isachardot}{\kern0pt}entails}\ {\isacharparenleft}{\kern0pt}\isaconst{sri{\isacharunderscore}{\kern0pt}host{\isachardot}{\kern0pt}sri{\isacharunderscore}{\kern0pt}derives}\ \isavar{E}\ \isavar{ar}\ \isavar{ante}\ {\isacharparenleft}{\kern0pt}\isaconst{sri{\isacharunderscore}{\kern0pt}tab{\isachardot}{\kern0pt}sgf{\isacharunderscore}{\kern0pt}gfix}\ \isavar{E}\ \isavar{ar}{\isacharparenright}{\kern0pt}\ \isavar{bnd}{\isacharparenright}{\kern0pt}\ \isabound{{\isasymDelta}}\ \isabound{{\isasymphi}}\ {\isasymLongrightarrow}\ \isaconst{prf{\isacharunderscore}{\kern0pt}derives{\isachardot}{\kern0pt}entails}\ {\isacharparenleft}{\kern0pt}\isaconst{sri{\isacharunderscore}{\kern0pt}host{\isachardot}{\kern0pt}sri{\isacharunderscore}{\kern0pt}derives}\ \isavar{E}\ \isavar{ar}\ \isavar{ante}\ {\isacharparenleft}{\kern0pt}\isaconst{sri{\isacharunderscore}{\kern0pt}tab{\isachardot}{\kern0pt}sgf{\isacharunderscore}{\kern0pt}gfix}\ \isavar{E}\ \isavar{ar}{\isacharparenright}{\kern0pt}\ \isavar{bnd}{\isacharparenright}{\kern0pt}\ \isabound{{\isasymTheta}}\ \isabound{{\isasymphi}}{\isacharsemicolon}{\kern0pt}\ \isaconst{c{\isadigit{3}}x{\isacharunderscore}{\kern0pt}tr{\isachardot}{\kern0pt}c{\isadigit{3}}x{\isacharunderscore}{\kern0pt}Nw}\ \isavar{E}\ \isavar{ar}\ \isavar{ante}\ \isavar{bnd}\ \isabound{{\isasymTheta}}\ \isabound{z}{\isacharsemicolon}{\kern0pt}\ \isaconst{prf{\isacharunderscore}{\kern0pt}derives{\isachardot}{\kern0pt}entails}\ {\isacharparenleft}{\kern0pt}\isaconst{sri{\isacharunderscore}{\kern0pt}host{\isachardot}{\kern0pt}sri{\isacharunderscore}{\kern0pt}derives}\ \isavar{E}\ \isavar{ar}\ \isavar{ante}\ {\isacharparenleft}{\kern0pt}\isaconst{sri{\isacharunderscore}{\kern0pt}tab{\isachardot}{\kern0pt}sgf{\isacharunderscore}{\kern0pt}gfix}\ \isavar{E}\ \isavar{ar}{\isacharparenright}{\kern0pt}\ \isavar{bnd}{\isacharparenright}{\kern0pt}\ \isabound{{\isasymTheta}}\ {\isacharparenleft}{\kern0pt}\isabound{P}\ \isactrlbold {\isasymcdot}\ \isaconst{trP}\ \isactrlbold {\isadigit{0}}\ {\isacharparenleft}{\kern0pt}\isaconst{mkAppS}\ \isavar{C}\ {\isacharparenleft}{\kern0pt}\isaconst{trNumC}\ \isabound{z}{\isacharparenright}{\kern0pt}{\isacharparenright}{\kern0pt}\ {\isacharparenleft}{\kern0pt}\isactrlbold n\isaconst{Suc}\ {\isadigit{0}}{\isacharparenright}{\kern0pt}{\isacharparenright}{\kern0pt}{\isasymrbrakk}\ {\isasymLongrightarrow}\ \isaconst{prf{\isacharunderscore}{\kern0pt}derives{\isachardot}{\kern0pt}entails}\ {\isacharparenleft}{\kern0pt}\isaconst{sri{\isacharunderscore}{\kern0pt}host{\isachardot}{\kern0pt}sri{\isacharunderscore}{\kern0pt}derives}\ \isavar{E}\ \isavar{ar}\ \isavar{ante}\ {\isacharparenleft}{\kern0pt}\isaconst{sri{\isacharunderscore}{\kern0pt}tab{\isachardot}{\kern0pt}sgf{\isacharunderscore}{\kern0pt}gfix}\ \isavar{E}\ \isavar{ar}{\isacharparenright}{\kern0pt}\ \isavar{bnd}{\isacharparenright}{\kern0pt}\ \isabound{{\isasymTheta}}\ {\isacharparenleft}{\kern0pt}\isavar{R}\ \isactrlbold {\isasymcdot}\ \isabound{z}{\isacharparenright}{\kern0pt}{\isacharsemicolon}{\kern0pt}\ \isaconst{prf{\isacharunderscore}{\kern0pt}derives{\isachardot}{\kern0pt}entails}\ {\isacharparenleft}{\kern0pt}\isaconst{sri{\isacharunderscore}{\kern0pt}host{\isachardot}{\kern0pt}sri{\isacharunderscore}{\kern0pt}derives}\ \isavar{E}\ \isavar{ar}\ \isavar{ante}\ {\isacharparenleft}{\kern0pt}\isaconst{sri{\isacharunderscore}{\kern0pt}tab{\isachardot}{\kern0pt}sgf{\isacharunderscore}{\kern0pt}gfix}\ \isavar{E}\ \isavar{ar}{\isacharparenright}{\kern0pt}\ \isavar{bnd}{\isacharparenright}{\kern0pt}\ \isabound{{\isasymDelta}}\ {\isacharparenleft}{\kern0pt}\isaconst{trEnvP}\ \isabound{P}\ {\isacharparenleft}{\kern0pt}\isaconst{trP}\ \isactrlbold {\isadigit{0}}\ {\isacharparenleft}{\kern0pt}\isaconst{lvpRcO}\ \isavar{C}\ \isabound{w}\ \isabound{x}\ \isabound{y}{\isacharparenright}{\kern0pt}\ {\isacharparenleft}{\kern0pt}\isactrlbold n\isaconst{Suc}\ {\isadigit{0}}{\isacharparenright}{\kern0pt}{\isacharparenright}{\kern0pt}\ {\isasymdownharpoonleft}\ \isaconst{disjL}\ {\isacharparenleft}{\kern0pt}\isaconst{trClauses}\ {\isacharat}{\kern0pt}\ \isaconst{c{\isadigit{3}}xExt}\ \isavar{sps}{\isacharparenright}{\kern0pt}{\isacharparenright}{\kern0pt}{\isasymrbrakk}\ {\isasymLongrightarrow}\ \isaconst{prf{\isacharunderscore}{\kern0pt}derives{\isachardot}{\kern0pt}entails}\ {\isacharparenleft}{\kern0pt}\isaconst{sri{\isacharunderscore}{\kern0pt}host{\isachardot}{\kern0pt}sri{\isacharunderscore}{\kern0pt}derives}\ \isavar{E}\ \isavar{ar}\ \isavar{ante}\ {\isacharparenleft}{\kern0pt}\isaconst{sri{\isacharunderscore}{\kern0pt}tab{\isachardot}{\kern0pt}sgf{\isacharunderscore}{\kern0pt}gfix}\ \isavar{E}\ \isavar{ar}{\isacharparenright}{\kern0pt}\ \isavar{bnd}{\isacharparenright}{\kern0pt}\ \isabound{{\isasymDelta}}\ {\isacharparenleft}{\kern0pt}\isaconst{c{\isadigit{3}}xF}\ {\isadigit{1}}{\isadigit{0}}\ {\isacharbrackleft}{\kern0pt}\isabound{w}{\isacharcomma}{\kern0pt}\ \isabound{x}{\isacharbrackright}{\kern0pt}\ {\isacharparenleft}{\kern0pt}\isavar{R}\ \isactrlbold {\isasymcdot}\ \isabound{y}{\isacharparenright}{\kern0pt}{\isacharparenright}{\kern0pt}{\isasymrbrakk}\ {\isasymLongrightarrow}\ {\isasymforall}\isabound{{\isasymGamma}}\ \isabound{n}\ \isabound{{\isasymrho}}\ \isabound{{\isasymsigma}}\ \isabound{d}{\isachardot}{\kern0pt}\ \isaconst{wfcW}\ {\isacharparenleft}{\kern0pt}\isaconst{wftx}\ \isavar{E}{\isacharparenright}{\kern0pt}\ \isabound{{\isasymGamma}}\ {\isasymlongrightarrow}\ \isaconst{c{\isadigit{3}}x{\isacharunderscore}{\kern0pt}trc{\isachardot}{\kern0pt}c{\isadigit{3}}x{\isacharunderscore}{\kern0pt}CtxExt}\ \isavar{E}\ \isavar{ar}\ \isavar{ante}\ \isavar{bnd}\ \isavar{{\isasymGamma}b}\ \isabound{{\isasymGamma}}\ {\isasymlongrightarrow}\ \isaconst{fresh}\ \isabound{n}\ \isavar{{\isasymphi}}\ {\isasymlongrightarrow}\ \isaconst{wftx}\ \isavar{E}\ \isavar{{\isasymphi}}\ {\isasymlongrightarrow}\ \isaconst{c{\isadigit{3}}x{\isacharunderscore}{\kern0pt}trc{\isachardot}{\kern0pt}c{\isadigit{3}}x{\isacharunderscore}{\kern0pt}Env}\ \isavar{E}\ \isavar{ar}\ \isavar{ante}\ \isavar{bnd}\ \isabound{{\isasymGamma}}\ \isavar{R}\ \isavar{C}\ \isavar{K}\ \isabound{n}\ \isabound{{\isasymrho}}\ \isabound{{\isasymsigma}}\ {\isasymlongrightarrow}\ \isaconst{c{\isadigit{3}}x{\isacharunderscore}{\kern0pt}depth}\ \isavar{{\isasymphi}}\ {\isasymle}\ \isabound{d}\ {\isasymlongrightarrow}\ \isaconst{prf{\isacharunderscore}{\kern0pt}derives{\isachardot}{\kern0pt}entails}\ {\isacharparenleft}{\kern0pt}\isaconst{sri{\isacharunderscore}{\kern0pt}host{\isachardot}{\kern0pt}sri{\isacharunderscore}{\kern0pt}derives}\ \isavar{E}\ \isavar{ar}\ \isavar{ante}\ {\isacharparenleft}{\kern0pt}\isaconst{sri{\isacharunderscore}{\kern0pt}tab{\isachardot}{\kern0pt}sgf{\isacharunderscore}{\kern0pt}gfix}\ \isavar{E}\ \isavar{ar}{\isacharparenright}{\kern0pt}\ \isavar{bnd}{\isacharparenright}{\kern0pt}\ \isabound{{\isasymGamma}}\ {\isacharparenleft}{\kern0pt}\isaconst{bsub}\ {\isacharparenleft}{\kern0pt}\isaconst{trP}\ \isactrlbold {\isadigit{0}}\ {\isacharparenleft}{\kern0pt}\isaconst{qC}\ \isabound{{\isasymsigma}}\ {\isadigit{0}}\ \isavar{{\isasymphi}}{\isacharparenright}{\kern0pt}\ {\isacharparenleft}{\kern0pt}\isactrlbold n\isaconst{Suc}\ {\isadigit{0}}{\isacharparenright}{\kern0pt}{\isacharparenright}{\kern0pt}\ {\isacharparenleft}{\kern0pt}\isaconst{c{\isadigit{3}}x{\isacharunderscore}{\kern0pt}tr{\isachardot}{\kern0pt}c{\isadigit{3}}x{\isacharunderscore}{\kern0pt}DN}\ \isavar{Phi}\ \isavar{M}\ \isabound{d}{\isacharparenright}{\kern0pt}{\isacharparenright}{\kern0pt}\ {\isasymlongrightarrow}\ \isaconst{prf{\isacharunderscore}{\kern0pt}derives{\isachardot}{\kern0pt}entails}\ {\isacharparenleft}{\kern0pt}\isaconst{sri{\isacharunderscore}{\kern0pt}host{\isachardot}{\kern0pt}sri{\isacharunderscore}{\kern0pt}derives}\ \isavar{E}\ \isavar{ar}\ \isavar{ante}\ {\isacharparenleft}{\kern0pt}\isaconst{sri{\isacharunderscore}{\kern0pt}tab{\isachardot}{\kern0pt}sgf{\isacharunderscore}{\kern0pt}gfix}\ \isavar{E}\ \isavar{ar}{\isacharparenright}{\kern0pt}\ \isavar{bnd}{\isacharparenright}{\kern0pt}\ \isabound{{\isasymGamma}}\ {\isacharparenleft}{\kern0pt}\isabound{{\isasymrho}}\ {\isasymdownharpoonleft}\ \isavar{{\isasymphi}}{\isacharparenright}{\kern0pt}}%
}%
\SNIP{SIGA-Paper-Statements:context:c3x-trG+1-0}{%
\isakeywordONE{context}\isamarkupfalse%
\ c{\isadigit{3}}x{\isacharunderscore}{\kern0pt}trG%
}%
\SNIP{SIGA-Paper-Statements:thm:c3x-DI+1-0}{%
\isakeywordONE{thm}\isamarkupfalse%
\ c{\isadigit{3}}x{\isacharunderscore}{\kern0pt}DI%
\isanewline%
}%
\SNIP{SIGA-Paper-Statements:thm:c3x-DI+1-1}{%
\isa{{\isasymlbrakk}\isaconst{c{\isadigit{3}}x{\isacharunderscore}{\kern0pt}trG}\ \isavar{slt}\ \isavar{sR}\ \isavar{E}\ \isavar{ar}\ \isavar{lv}\ \isavar{ante}\ \isavar{bnd}\ \isavar{Phi}{\isacharsemicolon}{\kern0pt}\ \isaconst{wftx}\ \isavar{E}\ \isavar{M}{\isacharsemicolon}{\kern0pt}\ \isaconst{wfcW}\ {\isacharparenleft}{\kern0pt}\isaconst{wftx}\ \isavar{E}{\isacharparenright}{\kern0pt}\ \isavar{{\isasymGamma}}{\isacharsemicolon}{\kern0pt}\ \isaconst{prf{\isacharunderscore}{\kern0pt}derives{\isachardot}{\kern0pt}entails}\ {\isacharparenleft}{\kern0pt}\isaconst{sri{\isacharunderscore}{\kern0pt}host{\isachardot}{\kern0pt}sri{\isacharunderscore}{\kern0pt}derives}\ \isavar{E}\ \isavar{ar}\ \isavar{ante}\ {\isacharparenleft}{\kern0pt}\isaconst{sri{\isacharunderscore}{\kern0pt}tab{\isachardot}{\kern0pt}sgf{\isacharunderscore}{\kern0pt}gfix}\ \isavar{E}\ \isavar{ar}{\isacharparenright}{\kern0pt}\ \isavar{bnd}{\isacharparenright}{\kern0pt}\ \isavar{{\isasymGamma}}\ {\isacharparenleft}{\kern0pt}\isaconst{trmGfix}\ \isavar{Phi}\ \isactrlbold {\isasymcdot}\ \isavar{x}{\isacharparenright}{\kern0pt}{\isacharsemicolon}{\kern0pt}\ \isaconst{prf{\isacharunderscore}{\kern0pt}derives{\isachardot}{\kern0pt}entails}\ {\isacharparenleft}{\kern0pt}\isaconst{sri{\isacharunderscore}{\kern0pt}host{\isachardot}{\kern0pt}sri{\isacharunderscore}{\kern0pt}derives}\ \isavar{E}\ \isavar{ar}\ \isavar{ante}\ {\isacharparenleft}{\kern0pt}\isaconst{sri{\isacharunderscore}{\kern0pt}tab{\isachardot}{\kern0pt}sgf{\isacharunderscore}{\kern0pt}gfix}\ \isavar{E}\ \isavar{ar}{\isacharparenright}{\kern0pt}\ \isavar{bnd}{\isacharparenright}{\kern0pt}\ \isavar{{\isasymGamma}}\ {\isacharparenleft}{\kern0pt}\isavar{x}\ \isactrlbold N{\isacharparenright}{\kern0pt}{\isacharsemicolon}{\kern0pt}\ {\isasymAnd}\isabound{{\isasymDelta}}\ \isabound{z}{\isachardot}{\kern0pt}\ {\isasymlbrakk}\isaconst{wfcW}\ {\isacharparenleft}{\kern0pt}\isaconst{wftx}\ \isavar{E}{\isacharparenright}{\kern0pt}\ \isabound{{\isasymDelta}}{\isacharsemicolon}{\kern0pt}\ {\isasymAnd}\isabound{{\isasymphi}}{\isachardot}{\kern0pt}\ \isaconst{prf{\isacharunderscore}{\kern0pt}derives{\isachardot}{\kern0pt}entails}\ {\isacharparenleft}{\kern0pt}\isaconst{sri{\isacharunderscore}{\kern0pt}host{\isachardot}{\kern0pt}sri{\isacharunderscore}{\kern0pt}derives}\ \isavar{E}\ \isavar{ar}\ \isavar{ante}\ {\isacharparenleft}{\kern0pt}\isaconst{sri{\isacharunderscore}{\kern0pt}tab{\isachardot}{\kern0pt}sgf{\isacharunderscore}{\kern0pt}gfix}\ \isavar{E}\ \isavar{ar}{\isacharparenright}{\kern0pt}\ \isavar{bnd}{\isacharparenright}{\kern0pt}\ \isavar{{\isasymGamma}}\ \isabound{{\isasymphi}}\ {\isasymLongrightarrow}\ \isaconst{prf{\isacharunderscore}{\kern0pt}derives{\isachardot}{\kern0pt}entails}\ {\isacharparenleft}{\kern0pt}\isaconst{sri{\isacharunderscore}{\kern0pt}host{\isachardot}{\kern0pt}sri{\isacharunderscore}{\kern0pt}derives}\ \isavar{E}\ \isavar{ar}\ \isavar{ante}\ {\isacharparenleft}{\kern0pt}\isaconst{sri{\isacharunderscore}{\kern0pt}tab{\isachardot}{\kern0pt}sgf{\isacharunderscore}{\kern0pt}gfix}\ \isavar{E}\ \isavar{ar}{\isacharparenright}{\kern0pt}\ \isavar{bnd}{\isacharparenright}{\kern0pt}\ \isabound{{\isasymDelta}}\ \isabound{{\isasymphi}}{\isacharsemicolon}{\kern0pt}\ \isaconst{wft}\ \isabound{z}{\isacharsemicolon}{\kern0pt}\ \isaconst{prf{\isacharunderscore}{\kern0pt}derives{\isachardot}{\kern0pt}entails}\ {\isacharparenleft}{\kern0pt}\isaconst{sri{\isacharunderscore}{\kern0pt}host{\isachardot}{\kern0pt}sri{\isacharunderscore}{\kern0pt}derives}\ \isavar{E}\ \isavar{ar}\ \isavar{ante}\ {\isacharparenleft}{\kern0pt}\isaconst{sri{\isacharunderscore}{\kern0pt}tab{\isachardot}{\kern0pt}sgf{\isacharunderscore}{\kern0pt}gfix}\ \isavar{E}\ \isavar{ar}{\isacharparenright}{\kern0pt}\ \isavar{bnd}{\isacharparenright}{\kern0pt}\ \isabound{{\isasymDelta}}\ {\isacharparenleft}{\kern0pt}\isabound{z}\ \isactrlbold N{\isacharparenright}{\kern0pt}{\isacharsemicolon}{\kern0pt}\ \isaconst{prf{\isacharunderscore}{\kern0pt}derives{\isachardot}{\kern0pt}entails}\ {\isacharparenleft}{\kern0pt}\isaconst{sri{\isacharunderscore}{\kern0pt}host{\isachardot}{\kern0pt}sri{\isacharunderscore}{\kern0pt}derives}\ \isavar{E}\ \isavar{ar}\ \isavar{ante}\ {\isacharparenleft}{\kern0pt}\isaconst{sri{\isacharunderscore}{\kern0pt}tab{\isachardot}{\kern0pt}sgf{\isacharunderscore}{\kern0pt}gfix}\ \isavar{E}\ \isavar{ar}{\isacharparenright}{\kern0pt}\ \isavar{bnd}{\isacharparenright}{\kern0pt}\ \isabound{{\isasymDelta}}\ {\isacharparenleft}{\kern0pt}\isaconst{gsub}\ {\isacharparenleft}{\kern0pt}\isactrlbold {\isasymlambda}\isaconst{c{\isadigit{3}}x{\isacharunderscore}{\kern0pt}tr{\isachardot}{\kern0pt}c{\isadigit{3}}x{\isacharunderscore}{\kern0pt}DN}\ \isavar{Phi}\ \isavar{M}\ \isavar{k}{\isacharparenright}{\kern0pt}\ \isabound{z}\ \isavar{Phi}{\isacharparenright}{\kern0pt}{\isasymrbrakk}\ {\isasymLongrightarrow}\ \isaconst{prf{\isacharunderscore}{\kern0pt}derives{\isachardot}{\kern0pt}entails}\ {\isacharparenleft}{\kern0pt}\isaconst{sri{\isacharunderscore}{\kern0pt}host{\isachardot}{\kern0pt}sri{\isacharunderscore}{\kern0pt}derives}\ \isavar{E}\ \isavar{ar}\ \isavar{ante}\ {\isacharparenleft}{\kern0pt}\isaconst{sri{\isacharunderscore}{\kern0pt}tab{\isachardot}{\kern0pt}sgf{\isacharunderscore}{\kern0pt}gfix}\ \isavar{E}\ \isavar{ar}{\isacharparenright}{\kern0pt}\ \isavar{bnd}{\isacharparenright}{\kern0pt}\ \isabound{{\isasymDelta}}\ {\isacharparenleft}{\kern0pt}\isaconst{bsub}\ \isabound{z}\ \isavar{M}{\isacharparenright}{\kern0pt}{\isasymrbrakk}\ {\isasymLongrightarrow}\ \isaconst{prf{\isacharunderscore}{\kern0pt}derives{\isachardot}{\kern0pt}entails}\ {\isacharparenleft}{\kern0pt}\isaconst{sri{\isacharunderscore}{\kern0pt}host{\isachardot}{\kern0pt}sri{\isacharunderscore}{\kern0pt}derives}\ \isavar{E}\ \isavar{ar}\ \isavar{ante}\ {\isacharparenleft}{\kern0pt}\isaconst{sri{\isacharunderscore}{\kern0pt}tab{\isachardot}{\kern0pt}sgf{\isacharunderscore}{\kern0pt}gfix}\ \isavar{E}\ \isavar{ar}{\isacharparenright}{\kern0pt}\ \isavar{bnd}{\isacharparenright}{\kern0pt}\ \isavar{{\isasymGamma}}\ {\isacharparenleft}{\kern0pt}\isaconst{bsub}\ \isavar{x}\ {\isacharparenleft}{\kern0pt}\isaconst{c{\isadigit{3}}x{\isacharunderscore}{\kern0pt}tr{\isachardot}{\kern0pt}c{\isadigit{3}}x{\isacharunderscore}{\kern0pt}DN}\ \isavar{Phi}\ \isavar{M}\ \isavar{k}{\isacharparenright}{\kern0pt}{\isacharparenright}{\kern0pt}}%
}%
\SNIP{SIGA-Paper-Statements:context:lvgb+1-0}{%
\isakeywordONE{context}\isamarkupfalse%
\ lvgb%
}%
\SNIP{SIGA-Paper-Statements:thm:lg-B-num+1-0}{%
\isakeywordONE{thm}\isamarkupfalse%
\ lg{\isacharunderscore}{\kern0pt}B{\isacharunderscore}{\kern0pt}num%
\isanewline%
}%
\SNIP{SIGA-Paper-Statements:thm:lg-B-num+1-1}{%
\isa{{\isasymlbrakk}\isaconst{lvgb}\ \isavar{Rv}\ \isavar{Ltv}{\isacharsemicolon}{\kern0pt}\ \isavar{{\isasymGamma}}\ {\isasymturnstile}\ \isavar{w}\ \isactrlbold N{\isasymrbrakk}\ {\isasymLongrightarrow}\ \isavar{{\isasymGamma}}\ {\isasymturnstile}\ \isavar{Rv}\ \isactrlbold {\isasymcdot}\ \isavar{w}\ \isactrlbold {\isasymcdot}\ {\isacharparenleft}{\kern0pt}\isactrlbold n\isavar{b}{\isacharparenright}{\kern0pt}\ \isactrlbold B}%
}%
\SNIP{SIGA-Paper-Statements:context:lvg0+8-0}{%
\isakeywordONE{context}\isamarkupfalse%
\ lvg{\isadigit{0}}%
}%
\SNIP{SIGA-Paper-Statements:thm:lvg-hostK+1-0}{%
\isakeywordONE{thm}\isamarkupfalse%
\ lvg{\isacharunderscore}{\kern0pt}hostK%
\isanewline%
}%
\SNIP{SIGA-Paper-Statements:thm:lvg-hostK+1-1}{%
\isa{\isaconst{lvg{\isadigit{0}}}\ \isavar{Rv}\ \isavar{Ltv}\ {\isasymLongrightarrow}\ \isaconst{sgf{\isacharunderscore}{\kern0pt}host}\ {\isacharparenleft}{\kern0pt}{\isasymlambda}{\isacharunderscore}{\kern0pt}{\isachardot}{\kern0pt}\ \isavar{Ltv}{\isacharparenright}{\kern0pt}\ {\isacharparenleft}{\kern0pt}{\isasymlambda}{\isacharunderscore}{\kern0pt}{\isachardot}{\kern0pt}\ \isavar{Rv}{\isacharparenright}{\kern0pt}\ {\isacharbraceleft}{\kern0pt}{\isadigit{1}}{\isadigit{0}}{\isacharcomma}{\kern0pt}\ {\isadigit{1}}{\isadigit{1}}{\isacharbraceright}{\kern0pt}\ \isaconst{lvnAr}\ \isaconst{lvnLv}\ {\isacharparenleft}{\kern0pt}\isaconst{lvgAnte}\ \isavar{Rv}\ {\isacharparenleft}{\kern0pt}\isaconst{lvgKU}\ \isavar{Rv}{\isacharparenright}{\kern0pt}\ {\isacharparenleft}{\kern0pt}\isaconst{lvgKH}\ \isavar{Rv}{\isacharparenright}{\kern0pt}{\isacharparenright}{\kern0pt}}%
}%
\SNIP{SIGA-Paper-Statements:thm:lvo-trcG0g+1-0}{%
\isakeywordONE{thm}\isamarkupfalse%
\ lvo{\isacharunderscore}{\kern0pt}trcG{\isadigit{0}}g%
\isanewline%
}%
\SNIP{SIGA-Paper-Statements:thm:lvo-trcG0g+1-1}{%
\isa{{\isasymlbrakk}\isaconst{lvg{\isadigit{0}}}\ \isavar{Rv}\ \isavar{Ltv}{\isacharsemicolon}{\kern0pt}\ \isaconst{wftx}\ {\isacharbraceleft}{\kern0pt}{\isadigit{1}}{\isadigit{0}}{\isacharcomma}{\kern0pt}\ {\isadigit{1}}{\isadigit{1}}{\isacharbraceright}{\kern0pt}\ \isavar{x}{\isasymrbrakk}\ {\isasymLongrightarrow}\ \isaconst{c{\isadigit{3}}x{\isacharunderscore}{\kern0pt}trcG}\ {\isacharparenleft}{\kern0pt}{\isasymlambda}{\isacharunderscore}{\kern0pt}{\isachardot}{\kern0pt}\ \isavar{Ltv}{\isacharparenright}{\kern0pt}\ {\isacharparenleft}{\kern0pt}{\isasymlambda}{\isacharunderscore}{\kern0pt}{\isachardot}{\kern0pt}\ \isavar{Rv}{\isacharparenright}{\kern0pt}\ {\isacharbraceleft}{\kern0pt}{\isadigit{1}}{\isadigit{0}}{\isacharcomma}{\kern0pt}\ {\isadigit{1}}{\isadigit{1}}{\isacharbraceright}{\kern0pt}\ \isaconst{lvnAr}\ \isaconst{lvnLv}\ {\isacharparenleft}{\kern0pt}\isaconst{lvgAnte}\ \isavar{Rv}\ {\isacharparenleft}{\kern0pt}\isaconst{lvgKU}\ \isavar{Rv}{\isacharparenright}{\kern0pt}\ {\isacharparenleft}{\kern0pt}\isaconst{lvgKH}\ \isavar{Rv}{\isacharparenright}{\kern0pt}{\isacharparenright}{\kern0pt}\ {\isacharparenleft}{\kern0pt}{\isasymlambda}{\isacharunderscore}{\kern0pt}\ {\isacharunderscore}{\kern0pt}{\isachardot}{\kern0pt}\ {\isacharbrackleft}{\kern0pt}{\isacharbrackright}{\kern0pt}{\isacharparenright}{\kern0pt}\ {\isacharparenleft}{\kern0pt}\isaconst{c{\isadigit{3}}xPhi}\ {\isacharparenleft}{\kern0pt}\isaconst{lvgS}\ \isavar{Rv}\ {\isacharparenleft}{\kern0pt}\isaconst{lvgKU}\ \isavar{Rv}{\isacharparenright}{\kern0pt}\ {\isacharparenleft}{\kern0pt}\isaconst{lvgKH}\ \isavar{Rv}{\isacharparenright}{\kern0pt}\ {\isacharparenleft}{\kern0pt}\isaconst{lift}\ {\isadigit{0}}\ {\isadigit{1}}{\isadigit{3}}\ \isavar{x}{\isacharparenright}{\kern0pt}\ {\isacharparenleft}{\kern0pt}\isaconst{lift}\ {\isadigit{0}}\ {\isadigit{1}}{\isadigit{6}}\ \isavar{x}{\isacharparenright}{\kern0pt}{\isacharparenright}{\kern0pt}{\isacharparenright}{\kern0pt}\ {\isacharparenleft}{\kern0pt}\isaconst{lvgS}\ \isavar{Rv}\ {\isacharparenleft}{\kern0pt}\isaconst{lvgKU}\ \isavar{Rv}{\isacharparenright}{\kern0pt}\ {\isacharparenleft}{\kern0pt}\isaconst{lvgKH}\ \isavar{Rv}{\isacharparenright}{\kern0pt}\ {\isacharparenleft}{\kern0pt}\isaconst{lift}\ {\isadigit{0}}\ {\isadigit{1}}{\isadigit{3}}\ \isavar{x}{\isacharparenright}{\kern0pt}\ {\isacharparenleft}{\kern0pt}\isaconst{lift}\ {\isadigit{0}}\ {\isadigit{1}}{\isadigit{6}}\ \isavar{x}{\isacharparenright}{\kern0pt}{\isacharparenright}{\kern0pt}}%
}%
\SNIP{SIGA-Paper-Statements:thm:lvo-trc0g+1-0}{%
\isakeywordONE{thm}\isamarkupfalse%
\ lvo{\isacharunderscore}{\kern0pt}trc{\isadigit{0}}g%
\isanewline%
}%
\SNIP{SIGA-Paper-Statements:thm:lvo-trc0g+1-1}{%
\isa{{\isasymlbrakk}\isaconst{lvg{\isadigit{0}}}\ \isavar{Rv}\ \isavar{Ltv}{\isacharsemicolon}{\kern0pt}\ \isaconst{wftx}\ {\isacharbraceleft}{\kern0pt}{\isadigit{1}}{\isadigit{0}}{\isacharcomma}{\kern0pt}\ {\isadigit{1}}{\isadigit{1}}{\isacharbraceright}{\kern0pt}\ \isavar{x}{\isasymrbrakk}\ {\isasymLongrightarrow}\ \isaconst{c{\isadigit{3}}x{\isacharunderscore}{\kern0pt}trc}\ {\isacharparenleft}{\kern0pt}{\isasymlambda}{\isacharunderscore}{\kern0pt}{\isachardot}{\kern0pt}\ \isavar{Ltv}{\isacharparenright}{\kern0pt}\ {\isacharparenleft}{\kern0pt}{\isasymlambda}{\isacharunderscore}{\kern0pt}{\isachardot}{\kern0pt}\ \isavar{Rv}{\isacharparenright}{\kern0pt}\ {\isacharbraceleft}{\kern0pt}{\isadigit{1}}{\isadigit{0}}{\isacharcomma}{\kern0pt}\ {\isadigit{1}}{\isadigit{1}}{\isacharbraceright}{\kern0pt}\ \isaconst{lvnAr}\ \isaconst{lvnLv}\ {\isacharparenleft}{\kern0pt}\isaconst{lvgAnte}\ \isavar{Rv}\ {\isacharparenleft}{\kern0pt}\isaconst{lvgKU}\ \isavar{Rv}{\isacharparenright}{\kern0pt}\ {\isacharparenleft}{\kern0pt}\isaconst{lvgKH}\ \isavar{Rv}{\isacharparenright}{\kern0pt}{\isacharparenright}{\kern0pt}\ {\isacharparenleft}{\kern0pt}\isaconst{c{\isadigit{3}}xPhi}\ {\isacharparenleft}{\kern0pt}\isaconst{lvgS}\ \isavar{Rv}\ {\isacharparenleft}{\kern0pt}\isaconst{lvgKU}\ \isavar{Rv}{\isacharparenright}{\kern0pt}\ {\isacharparenleft}{\kern0pt}\isaconst{lvgKH}\ \isavar{Rv}{\isacharparenright}{\kern0pt}\ {\isacharparenleft}{\kern0pt}\isaconst{lift}\ {\isadigit{0}}\ {\isadigit{1}}{\isadigit{3}}\ \isavar{x}{\isacharparenright}{\kern0pt}\ {\isacharparenleft}{\kern0pt}\isaconst{lift}\ {\isadigit{0}}\ {\isadigit{1}}{\isadigit{6}}\ \isavar{x}{\isacharparenright}{\kern0pt}{\isacharparenright}{\kern0pt}{\isacharparenright}{\kern0pt}\ {\isacharparenleft}{\kern0pt}\isaconst{lvgS}\ \isavar{Rv}\ {\isacharparenleft}{\kern0pt}\isaconst{lvgKU}\ \isavar{Rv}{\isacharparenright}{\kern0pt}\ {\isacharparenleft}{\kern0pt}\isaconst{lvgKH}\ \isavar{Rv}{\isacharparenright}{\kern0pt}\ {\isacharparenleft}{\kern0pt}\isaconst{lift}\ {\isadigit{0}}\ {\isadigit{1}}{\isadigit{3}}\ \isavar{x}{\isacharparenright}{\kern0pt}\ {\isacharparenleft}{\kern0pt}\isaconst{lift}\ {\isadigit{0}}\ {\isadigit{1}}{\isadigit{6}}\ \isavar{x}{\isacharparenright}{\kern0pt}{\isacharparenright}{\kern0pt}}%
}%
\SNIP{SIGA-Paper-Statements:thm:lvo-Ttg+1-0}{%
\isakeywordONE{thm}\isamarkupfalse%
\ lvo{\isacharunderscore}{\kern0pt}Ttg%
\isanewline%
}%
\SNIP{SIGA-Paper-Statements:thm:lvo-Ttg+1-1}{%
\isa{\isaconst{lvg{\isadigit{0}}}\ \isavar{Rv}\ \isavar{Ltv}\ {\isasymLongrightarrow}\ \isaconst{trmGfix}\ {\isacharparenleft}{\kern0pt}\isaconst{c{\isadigit{3}}xPhi}\ {\isacharparenleft}{\kern0pt}\isaconst{lvgS}\ \isavar{Rv}\ \isavar{KU}\ \isavar{KH}\ {\isacharparenleft}{\kern0pt}\isaconst{lift}\ {\isadigit{0}}\ {\isadigit{1}}{\isadigit{3}}\ \isavar{x}{\isacharparenright}{\kern0pt}\ {\isacharparenleft}{\kern0pt}\isaconst{lift}\ {\isadigit{0}}\ {\isadigit{1}}{\isadigit{6}}\ \isavar{x}{\isacharparenright}{\kern0pt}{\isacharparenright}{\kern0pt}{\isacharparenright}{\kern0pt}\ {\isacharequal}{\kern0pt}\ \isaconst{lvgTO}\ \isavar{Rv}\ \isavar{KU}\ \isavar{KH}\ \isavar{x}}%
}%
\SNIP{SIGA-Paper-Statements:thm:tcs-synR+1-0}{%
\isakeywordONE{thm}\isamarkupfalse%
\ tcs{\isacharunderscore}{\kern0pt}synR%
\isanewline%
}%
\SNIP{SIGA-Paper-Statements:thm:tcs-synR+1-1}{%
\isa{\isaconst{lvg{\isadigit{0}}}\ \isavar{Rv}\ \isavar{Ltv}\ {\isasymLongrightarrow}\ \isaconst{kar{\isadigit{2}}}\ \isaconst{tc{\isadigit{0}}{\isacharunderscore}{\kern0pt}Phi{\isadigit{0}}}\isasep\isanewline
}%
\SNIP{SIGA-Paper-Statements:thm:tcs-synR+1-2}{%
\isaconst{lvg{\isadigit{0}}}\ \isavar{Rv}\ \isavar{Ltv}\ {\isasymLongrightarrow}\ \isaconst{fresh}\ {\isadigit{2}}\ \isaconst{tc{\isadigit{0}}{\isacharunderscore}{\kern0pt}Phi{\isadigit{0}}}\isasep\isanewline
}%
\SNIP{SIGA-Paper-Statements:thm:tcs-synR+1-3}{%
\isaconst{lvg{\isadigit{0}}}\ \isavar{Rv}\ \isavar{Ltv}\ {\isasymLongrightarrow}\ \isaconst{Syntax{\isacharunderscore}{\kern0pt}Term{\isachardot}{\kern0pt}closed}\ {\isacharparenleft}{\kern0pt}\isactrlbold {\isasymlambda}{\isacharparenleft}{\kern0pt}\isactrlbold {\isasymlambda}\isaconst{tc{\isadigit{0}}{\isacharunderscore}{\kern0pt}Phi{\isadigit{0}}}{\isacharparenright}{\kern0pt}{\isacharparenright}{\kern0pt}\isasep\isanewline
}%
\SNIP{SIGA-Paper-Statements:thm:tcs-synR+1-4}{%
\isaconst{lvg{\isadigit{0}}}\ \isavar{Rv}\ \isavar{Ltv}\ {\isasymLongrightarrow}\ \isaconst{kar{\isadigit{2}}}\ {\isacharparenleft}{\kern0pt}\isaconst{trmGfix}\ \isaconst{tc{\isadigit{0}}{\isacharunderscore}{\kern0pt}Phi{\isadigit{0}}}{\isacharparenright}{\kern0pt}}%
}%
\SNIP{SIGA-Paper-Statements:thm:tcs-cS-eq+1-0}{%
\isakeywordONE{thm}\isamarkupfalse%
\ tcs{\isacharunderscore}{\kern0pt}cS{\isacharunderscore}{\kern0pt}eq%
\isanewline%
}%
\SNIP{SIGA-Paper-Statements:thm:tcs-cS-eq+1-1}{%
\isa{{\isasymlbrakk}\isaconst{lvg{\isadigit{0}}}\ \isavar{Rv}\ \isavar{Ltv}{\isacharsemicolon}{\kern0pt}\ \isavar{{\isasymGamma}}\ {\isasymturnstile}\ \isavar{y}\ \isactrlbold N{\isasymrbrakk}\ {\isasymLongrightarrow}\ \isavar{{\isasymGamma}}\ {\isasymturnstile}\ \isaconst{bsubC}\ {\isacharparenleft}{\kern0pt}\isaconst{trNumC}\ \isavar{y}{\isacharparenright}{\kern0pt}\ \isaconst{tc{\isadigit{0}}{\isacharunderscore}{\kern0pt}cS}\ \isactrlbold {\isacharequal}{\kern0pt}\ \isaconst{mkAppS}\ {\isacharparenleft}{\kern0pt}\isactrlbold n{\isasymlbrace}\isaconst{trmGfix}\ \isaconst{tc{\isadigit{0}}{\isacharunderscore}{\kern0pt}Phi{\isadigit{0}}}{\isasymrbrace}{\isacharparenright}{\kern0pt}\ {\isacharparenleft}{\kern0pt}\isaconst{trNumC}\ \isavar{y}{\isacharparenright}{\kern0pt}}%
}%
\SNIP{SIGA-Paper-Statements:thm:tcs-cS-pt+1-0}{%
\isakeywordONE{thm}\isamarkupfalse%
\ tcs{\isacharunderscore}{\kern0pt}cS{\isacharunderscore}{\kern0pt}pt%
\isanewline%
}%
\SNIP{SIGA-Paper-Statements:thm:tcs-cS-pt+1-1}{%
\isa{{\isasymlbrakk}\isaconst{lvg{\isadigit{0}}}\ \isavar{Rv}\ \isavar{Ltv}{\isacharsemicolon}{\kern0pt}\ \isavar{{\isasymGamma}}\ {\isasymturnstile}\ \isavar{y}\ \isactrlbold N{\isasymrbrakk}\ {\isasymLongrightarrow}\ \isavar{{\isasymGamma}}\ {\isasymturnstile}\ \isaconst{tc{\isadigit{0}}{\isacharunderscore}{\kern0pt}W}\ \isaconst{tc{\isadigit{0}}{\isacharunderscore}{\kern0pt}cS}\ \isavar{y}\ \isactrlbold {\isacharequal}{\kern0pt}\ \isaconst{trP}\ \isactrlbold {\isadigit{0}}\ {\isacharparenleft}{\kern0pt}\isaconst{mkAppS}\ {\isacharparenleft}{\kern0pt}\isactrlbold n{\isasymlbrace}\isaconst{trmGfix}\ \isaconst{tc{\isadigit{0}}{\isacharunderscore}{\kern0pt}Phi{\isadigit{0}}}{\isasymrbrace}{\isacharparenright}{\kern0pt}\ {\isacharparenleft}{\kern0pt}\isaconst{trNumC}\ \isavar{y}{\isacharparenright}{\kern0pt}{\isacharparenright}{\kern0pt}\ {\isacharparenleft}{\kern0pt}\isactrlbold n\isaconst{Suc}\ {\isadigit{0}}{\isacharparenright}{\kern0pt}}%
}%
\SNIP{SIGA-Paper-Statements:thm:lcz-indg+1-0}{%
\isakeywordONE{thm}\isamarkupfalse%
\ lcz{\isacharunderscore}{\kern0pt}indg%
\isanewline%
}%
\SNIP{SIGA-Paper-Statements:thm:lcz-indg+1-1}{%
\isa{{\isasymlbrakk}\isaconst{lvg{\isadigit{0}}}\ \isavar{Rv}\ \isavar{Ltv}{\isacharsemicolon}{\kern0pt}\ \isaconst{lvgAccLaw}\ \isavar{Rv}{\isacharsemicolon}{\kern0pt}\ \isaconst{Syntax{\isacharunderscore}{\kern0pt}Term{\isachardot}{\kern0pt}closed}\ {\isacharparenleft}{\kern0pt}\isactrlbold {\isasymlambda}\isavar{M}{\isacharparenright}{\kern0pt}{\isacharsemicolon}{\kern0pt}\ \isaconst{wftx}\ {\isacharbraceleft}{\kern0pt}{\isadigit{1}}{\isadigit{0}}{\isacharcomma}{\kern0pt}\ {\isadigit{1}}{\isadigit{1}}{\isacharbraceright}{\kern0pt}\ \isavar{M}{\isacharsemicolon}{\kern0pt}\ \isaconst{lbm{\isacharunderscore}{\kern0pt}StepPg}\ \isavar{Rv}\ \isavar{M}\ \isavar{bd}{\isacharsemicolon}{\kern0pt}\ \isaconst{wfcW}\ {\isacharparenleft}{\kern0pt}\isaconst{wftx}\ {\isacharbraceleft}{\kern0pt}{\isadigit{1}}{\isadigit{0}}{\isacharcomma}{\kern0pt}\ {\isadigit{1}}{\isadigit{1}}{\isacharbraceright}{\kern0pt}{\isacharparenright}{\kern0pt}\ \isavar{{\isasymGamma}}{\isacharsemicolon}{\kern0pt}\ \isaconst{wft}\ \isavar{y}{\isacharsemicolon}{\kern0pt}\ \isaconst{prf{\isacharunderscore}{\kern0pt}derives{\isachardot}{\kern0pt}entails}\ {\isacharparenleft}{\kern0pt}\isaconst{sri{\isacharunderscore}{\kern0pt}host{\isachardot}{\kern0pt}sri{\isacharunderscore}{\kern0pt}derives}\ {\isacharbraceleft}{\kern0pt}{\isadigit{1}}{\isadigit{0}}{\isacharcomma}{\kern0pt}\ {\isadigit{1}}{\isadigit{1}}{\isacharbraceright}{\kern0pt}\ \isaconst{lvnAr}\ {\isacharparenleft}{\kern0pt}\isaconst{lvgAnte}\ \isavar{Rv}\ {\isacharparenleft}{\kern0pt}\isaconst{lvgKU}\ \isavar{Rv}{\isacharparenright}{\kern0pt}\ {\isacharparenleft}{\kern0pt}\isaconst{lvgKH}\ \isavar{Rv}{\isacharparenright}{\kern0pt}{\isacharparenright}{\kern0pt}\ {\isacharparenleft}{\kern0pt}\isaconst{sri{\isacharunderscore}{\kern0pt}tab{\isachardot}{\kern0pt}sgf{\isacharunderscore}{\kern0pt}gfix}\ {\isacharbraceleft}{\kern0pt}{\isadigit{1}}{\isadigit{0}}{\isacharcomma}{\kern0pt}\ {\isadigit{1}}{\isadigit{1}}{\isacharbraceright}{\kern0pt}\ \isaconst{lvnAr}{\isacharparenright}{\kern0pt}\ \isavar{bd}{\isacharparenright}{\kern0pt}\ \isavar{{\isasymGamma}}\ {\isacharparenleft}{\kern0pt}\isavar{y}\ \isactrlbold N{\isacharparenright}{\kern0pt}{\isasymrbrakk}\ {\isasymLongrightarrow}\ \isaconst{prf{\isacharunderscore}{\kern0pt}derives{\isachardot}{\kern0pt}entails}\ {\isacharparenleft}{\kern0pt}\isaconst{sri{\isacharunderscore}{\kern0pt}host{\isachardot}{\kern0pt}sri{\isacharunderscore}{\kern0pt}derives}\ {\isacharbraceleft}{\kern0pt}{\isadigit{1}}{\isadigit{0}}{\isacharcomma}{\kern0pt}\ {\isadigit{1}}{\isadigit{1}}{\isacharbraceright}{\kern0pt}\ \isaconst{lvnAr}\ {\isacharparenleft}{\kern0pt}\isaconst{lvgAnte}\ \isavar{Rv}\ {\isacharparenleft}{\kern0pt}\isaconst{lvgKU}\ \isavar{Rv}{\isacharparenright}{\kern0pt}\ {\isacharparenleft}{\kern0pt}\isaconst{lvgKH}\ \isavar{Rv}{\isacharparenright}{\kern0pt}{\isacharparenright}{\kern0pt}\ {\isacharparenleft}{\kern0pt}\isaconst{sri{\isacharunderscore}{\kern0pt}tab{\isachardot}{\kern0pt}sgf{\isacharunderscore}{\kern0pt}gfix}\ {\isacharbraceleft}{\kern0pt}{\isadigit{1}}{\isadigit{0}}{\isacharcomma}{\kern0pt}\ {\isadigit{1}}{\isadigit{1}}{\isacharbraceright}{\kern0pt}\ \isaconst{lvnAr}{\isacharparenright}{\kern0pt}\ \isavar{bd}{\isacharparenright}{\kern0pt}\ \isavar{{\isasymGamma}}\ {\isacharparenleft}{\kern0pt}\isaconst{bsub}\ \isavar{y}\ \isavar{M}{\isacharparenright}{\kern0pt}}%
}%
\SNIP{SIGA-Paper-Statements:context:lvg+13-0}{%
\isakeywordONE{context}\isamarkupfalse%
\ lvg%
}%
\SNIP{SIGA-Paper-Statements:thm:lvp-RIoAg+1-0}{%
\isakeywordONE{thm}\isamarkupfalse%
\ lvp{\isacharunderscore}{\kern0pt}RIoAg%
\isanewline%
}%
\SNIP{SIGA-Paper-Statements:thm:lvp-RIoAg+1-1}{%
\isa{{\isasymlbrakk}\isaconst{lvg}\ \isavar{Rv}\ \isavar{Ltv}\ \isavar{Dv}{\isacharsemicolon}{\kern0pt}\ \isaconst{wft}\ \isavar{u}{\isacharsemicolon}{\kern0pt}\ \isaconst{wftx}\ {\isacharbraceleft}{\kern0pt}{\isadigit{1}}{\isadigit{0}}{\isacharcomma}{\kern0pt}\ {\isadigit{1}}{\isadigit{1}}{\isacharbraceright}{\kern0pt}\ \isavar{R}{\isacharsemicolon}{\kern0pt}\ \isaconst{wftx}\ {\isacharbraceleft}{\kern0pt}{\isadigit{1}}{\isadigit{0}}{\isacharcomma}{\kern0pt}\ {\isadigit{1}}{\isadigit{1}}{\isacharbraceright}{\kern0pt}\ \isavar{P}{\isacharsemicolon}{\kern0pt}\ \isaconst{wft}\ \isavar{C}{\isacharsemicolon}{\kern0pt}\ \isaconst{prf{\isacharunderscore}{\kern0pt}derives{\isachardot}{\kern0pt}entails}\ {\isacharparenleft}{\kern0pt}\isaconst{sri{\isacharunderscore}{\kern0pt}host{\isachardot}{\kern0pt}sri{\isacharunderscore}{\kern0pt}derives}\ {\isacharbraceleft}{\kern0pt}{\isadigit{1}}{\isadigit{0}}{\isacharcomma}{\kern0pt}\ {\isadigit{1}}{\isadigit{1}}{\isacharbraceright}{\kern0pt}\ \isaconst{lvnAr}\ {\isacharparenleft}{\kern0pt}\isaconst{lvgAnte}\ \isavar{Rv}\ {\isacharparenleft}{\kern0pt}\isaconst{lvgKU}\ \isavar{Rv}{\isacharparenright}{\kern0pt}\ {\isacharparenleft}{\kern0pt}\isaconst{lvgKH}\ \isavar{Rv}{\isacharparenright}{\kern0pt}{\isacharparenright}{\kern0pt}\ {\isacharparenleft}{\kern0pt}\isaconst{sri{\isacharunderscore}{\kern0pt}tab{\isachardot}{\kern0pt}sgf{\isacharunderscore}{\kern0pt}gfix}\ {\isacharbraceleft}{\kern0pt}{\isadigit{1}}{\isadigit{0}}{\isacharcomma}{\kern0pt}\ {\isadigit{1}}{\isadigit{1}}{\isacharbraceright}{\kern0pt}\ \isaconst{lvnAr}{\isacharparenright}{\kern0pt}\ {\isacharparenleft}{\kern0pt}{\isasymlambda}{\isacharunderscore}{\kern0pt}\ {\isacharunderscore}{\kern0pt}{\isachardot}{\kern0pt}\ {\isacharbrackleft}{\kern0pt}{\isacharbrackright}{\kern0pt}{\isacharparenright}{\kern0pt}{\isacharparenright}{\kern0pt}\ \isavar{{\isasymDelta}}\ {\isacharparenleft}{\kern0pt}\isavar{C}\ \isactrlbold N{\isacharparenright}{\kern0pt}{\isacharsemicolon}{\kern0pt}\ {\isasymAnd}\isabound{{\isasymTheta}}\ \isabound{v}{\isachardot}{\kern0pt}\ {\isasymlbrakk}\isaconst{wfcW}\ {\isacharparenleft}{\kern0pt}\isaconst{wftx}\ {\isacharbraceleft}{\kern0pt}{\isadigit{1}}{\isadigit{0}}{\isacharcomma}{\kern0pt}\ {\isadigit{1}}{\isadigit{1}}{\isacharbraceright}{\kern0pt}{\isacharparenright}{\kern0pt}\ \isabound{{\isasymTheta}}{\isacharsemicolon}{\kern0pt}\ {\isasymAnd}\isabound{{\isasymphi}}{\isachardot}{\kern0pt}\ \isaconst{prf{\isacharunderscore}{\kern0pt}derives{\isachardot}{\kern0pt}entails}\ {\isacharparenleft}{\kern0pt}\isaconst{sri{\isacharunderscore}{\kern0pt}host{\isachardot}{\kern0pt}sri{\isacharunderscore}{\kern0pt}derives}\ {\isacharbraceleft}{\kern0pt}{\isadigit{1}}{\isadigit{0}}{\isacharcomma}{\kern0pt}\ {\isadigit{1}}{\isadigit{1}}{\isacharbraceright}{\kern0pt}\ \isaconst{lvnAr}\ {\isacharparenleft}{\kern0pt}\isaconst{lvgAnte}\ \isavar{Rv}\ {\isacharparenleft}{\kern0pt}\isaconst{lvgKU}\ \isavar{Rv}{\isacharparenright}{\kern0pt}\ {\isacharparenleft}{\kern0pt}\isaconst{lvgKH}\ \isavar{Rv}{\isacharparenright}{\kern0pt}{\isacharparenright}{\kern0pt}\ {\isacharparenleft}{\kern0pt}\isaconst{sri{\isacharunderscore}{\kern0pt}tab{\isachardot}{\kern0pt}sgf{\isacharunderscore}{\kern0pt}gfix}\ {\isacharbraceleft}{\kern0pt}{\isadigit{1}}{\isadigit{0}}{\isacharcomma}{\kern0pt}\ {\isadigit{1}}{\isadigit{1}}{\isacharbraceright}{\kern0pt}\ \isaconst{lvnAr}{\isacharparenright}{\kern0pt}\ {\isacharparenleft}{\kern0pt}{\isasymlambda}{\isacharunderscore}{\kern0pt}\ {\isacharunderscore}{\kern0pt}{\isachardot}{\kern0pt}\ {\isacharbrackleft}{\kern0pt}{\isacharbrackright}{\kern0pt}{\isacharparenright}{\kern0pt}{\isacharparenright}{\kern0pt}\ \isavar{{\isasymDelta}}\ \isabound{{\isasymphi}}\ {\isasymLongrightarrow}\ \isaconst{prf{\isacharunderscore}{\kern0pt}derives{\isachardot}{\kern0pt}entails}\ {\isacharparenleft}{\kern0pt}\isaconst{sri{\isacharunderscore}{\kern0pt}host{\isachardot}{\kern0pt}sri{\isacharunderscore}{\kern0pt}derives}\ {\isacharbraceleft}{\kern0pt}{\isadigit{1}}{\isadigit{0}}{\isacharcomma}{\kern0pt}\ {\isadigit{1}}{\isadigit{1}}{\isacharbraceright}{\kern0pt}\ \isaconst{lvnAr}\ {\isacharparenleft}{\kern0pt}\isaconst{lvgAnte}\ \isavar{Rv}\ {\isacharparenleft}{\kern0pt}\isaconst{lvgKU}\ \isavar{Rv}{\isacharparenright}{\kern0pt}\ {\isacharparenleft}{\kern0pt}\isaconst{lvgKH}\ \isavar{Rv}{\isacharparenright}{\kern0pt}{\isacharparenright}{\kern0pt}\ {\isacharparenleft}{\kern0pt}\isaconst{sri{\isacharunderscore}{\kern0pt}tab{\isachardot}{\kern0pt}sgf{\isacharunderscore}{\kern0pt}gfix}\ {\isacharbraceleft}{\kern0pt}{\isadigit{1}}{\isadigit{0}}{\isacharcomma}{\kern0pt}\ {\isadigit{1}}{\isadigit{1}}{\isacharbraceright}{\kern0pt}\ \isaconst{lvnAr}{\isacharparenright}{\kern0pt}\ {\isacharparenleft}{\kern0pt}{\isasymlambda}{\isacharunderscore}{\kern0pt}\ {\isacharunderscore}{\kern0pt}{\isachardot}{\kern0pt}\ {\isacharbrackleft}{\kern0pt}{\isacharbrackright}{\kern0pt}{\isacharparenright}{\kern0pt}{\isacharparenright}{\kern0pt}\ \isabound{{\isasymTheta}}\ \isabound{{\isasymphi}}{\isacharsemicolon}{\kern0pt}\ \isaconst{prf{\isacharunderscore}{\kern0pt}derives{\isachardot}{\kern0pt}entails}\ {\isacharparenleft}{\kern0pt}\isaconst{sri{\isacharunderscore}{\kern0pt}host{\isachardot}{\kern0pt}sri{\isacharunderscore}{\kern0pt}derives}\ {\isacharbraceleft}{\kern0pt}{\isadigit{1}}{\isadigit{0}}{\isacharcomma}{\kern0pt}\ {\isadigit{1}}{\isadigit{1}}{\isacharbraceright}{\kern0pt}\ \isaconst{lvnAr}\ {\isacharparenleft}{\kern0pt}\isaconst{lvgAnte}\ \isavar{Rv}\ {\isacharparenleft}{\kern0pt}\isaconst{lvgKU}\ \isavar{Rv}{\isacharparenright}{\kern0pt}\ {\isacharparenleft}{\kern0pt}\isaconst{lvgKH}\ \isavar{Rv}{\isacharparenright}{\kern0pt}{\isacharparenright}{\kern0pt}\ {\isacharparenleft}{\kern0pt}\isaconst{sri{\isacharunderscore}{\kern0pt}tab{\isachardot}{\kern0pt}sgf{\isacharunderscore}{\kern0pt}gfix}\ {\isacharbraceleft}{\kern0pt}{\isadigit{1}}{\isadigit{0}}{\isacharcomma}{\kern0pt}\ {\isadigit{1}}{\isadigit{1}}{\isacharbraceright}{\kern0pt}\ \isaconst{lvnAr}{\isacharparenright}{\kern0pt}\ {\isacharparenleft}{\kern0pt}{\isasymlambda}{\isacharunderscore}{\kern0pt}\ {\isacharunderscore}{\kern0pt}{\isachardot}{\kern0pt}\ {\isacharbrackleft}{\kern0pt}{\isacharbrackright}{\kern0pt}{\isacharparenright}{\kern0pt}{\isacharparenright}{\kern0pt}\ \isabound{{\isasymTheta}}\ {\isacharparenleft}{\kern0pt}\isavar{P}\ \isactrlbold {\isasymcdot}\ \isabound{v}{\isacharparenright}{\kern0pt}{\isasymrbrakk}\ {\isasymLongrightarrow}\ \isaconst{prf{\isacharunderscore}{\kern0pt}derives{\isachardot}{\kern0pt}entails}\ {\isacharparenleft}{\kern0pt}\isaconst{sri{\isacharunderscore}{\kern0pt}host{\isachardot}{\kern0pt}sri{\isacharunderscore}{\kern0pt}derives}\ {\isacharbraceleft}{\kern0pt}{\isadigit{1}}{\isadigit{0}}{\isacharcomma}{\kern0pt}\ {\isadigit{1}}{\isadigit{1}}{\isacharbraceright}{\kern0pt}\ \isaconst{lvnAr}\ {\isacharparenleft}{\kern0pt}\isaconst{lvgAnte}\ \isavar{Rv}\ {\isacharparenleft}{\kern0pt}\isaconst{lvgKU}\ \isavar{Rv}{\isacharparenright}{\kern0pt}\ {\isacharparenleft}{\kern0pt}\isaconst{lvgKH}\ \isavar{Rv}{\isacharparenright}{\kern0pt}{\isacharparenright}{\kern0pt}\ {\isacharparenleft}{\kern0pt}\isaconst{sri{\isacharunderscore}{\kern0pt}tab{\isachardot}{\kern0pt}sgf{\isacharunderscore}{\kern0pt}gfix}\ {\isacharbraceleft}{\kern0pt}{\isadigit{1}}{\isadigit{0}}{\isacharcomma}{\kern0pt}\ {\isadigit{1}}{\isadigit{1}}{\isacharbraceright}{\kern0pt}\ \isaconst{lvnAr}{\isacharparenright}{\kern0pt}\ {\isacharparenleft}{\kern0pt}{\isasymlambda}{\isacharunderscore}{\kern0pt}\ {\isacharunderscore}{\kern0pt}{\isachardot}{\kern0pt}\ {\isacharbrackleft}{\kern0pt}{\isacharbrackright}{\kern0pt}{\isacharparenright}{\kern0pt}{\isacharparenright}{\kern0pt}\ \isabound{{\isasymTheta}}\ {\isacharparenleft}{\kern0pt}\isaconst{lvgTO}\ \isavar{Rv}\ {\isacharparenleft}{\kern0pt}\isaconst{lvgKU}\ \isavar{Rv}{\isacharparenright}{\kern0pt}\ {\isacharparenleft}{\kern0pt}\isaconst{lvgKH}\ \isavar{Rv}{\isacharparenright}{\kern0pt}\ \isavar{u}\ \isactrlbold {\isasymcdot}\ \isabound{v}{\isacharparenright}{\kern0pt}{\isacharsemicolon}{\kern0pt}\ {\isasymAnd}\isabound{{\isasymTheta}}\ \isabound{z}{\isachardot}{\kern0pt}\ {\isasymlbrakk}\isaconst{wfcW}\ {\isacharparenleft}{\kern0pt}\isaconst{wftx}\ {\isacharbraceleft}{\kern0pt}{\isadigit{1}}{\isadigit{0}}{\isacharcomma}{\kern0pt}\ {\isadigit{1}}{\isadigit{1}}{\isacharbraceright}{\kern0pt}{\isacharparenright}{\kern0pt}\ \isabound{{\isasymTheta}}{\isacharsemicolon}{\kern0pt}\ {\isasymAnd}\isabound{{\isasymphi}}{\isachardot}{\kern0pt}\ \isaconst{prf{\isacharunderscore}{\kern0pt}derives{\isachardot}{\kern0pt}entails}\ {\isacharparenleft}{\kern0pt}\isaconst{sri{\isacharunderscore}{\kern0pt}host{\isachardot}{\kern0pt}sri{\isacharunderscore}{\kern0pt}derives}\ {\isacharbraceleft}{\kern0pt}{\isadigit{1}}{\isadigit{0}}{\isacharcomma}{\kern0pt}\ {\isadigit{1}}{\isadigit{1}}{\isacharbraceright}{\kern0pt}\ \isaconst{lvnAr}\ {\isacharparenleft}{\kern0pt}\isaconst{lvgAnte}\ \isavar{Rv}\ {\isacharparenleft}{\kern0pt}\isaconst{lvgKU}\ \isavar{Rv}{\isacharparenright}{\kern0pt}\ {\isacharparenleft}{\kern0pt}\isaconst{lvgKH}\ \isavar{Rv}{\isacharparenright}{\kern0pt}{\isacharparenright}{\kern0pt}\ {\isacharparenleft}{\kern0pt}\isaconst{sri{\isacharunderscore}{\kern0pt}tab{\isachardot}{\kern0pt}sgf{\isacharunderscore}{\kern0pt}gfix}\ {\isacharbraceleft}{\kern0pt}{\isadigit{1}}{\isadigit{0}}{\isacharcomma}{\kern0pt}\ {\isadigit{1}}{\isadigit{1}}{\isacharbraceright}{\kern0pt}\ \isaconst{lvnAr}{\isacharparenright}{\kern0pt}\ {\isacharparenleft}{\kern0pt}{\isasymlambda}{\isacharunderscore}{\kern0pt}\ {\isacharunderscore}{\kern0pt}{\isachardot}{\kern0pt}\ {\isacharbrackleft}{\kern0pt}{\isacharbrackright}{\kern0pt}{\isacharparenright}{\kern0pt}{\isacharparenright}{\kern0pt}\ \isavar{{\isasymDelta}}\ \isabound{{\isasymphi}}\ {\isasymLongrightarrow}\ \isaconst{prf{\isacharunderscore}{\kern0pt}derives{\isachardot}{\kern0pt}entails}\ {\isacharparenleft}{\kern0pt}\isaconst{sri{\isacharunderscore}{\kern0pt}host{\isachardot}{\kern0pt}sri{\isacharunderscore}{\kern0pt}derives}\ {\isacharbraceleft}{\kern0pt}{\isadigit{1}}{\isadigit{0}}{\isacharcomma}{\kern0pt}\ {\isadigit{1}}{\isadigit{1}}{\isacharbraceright}{\kern0pt}\ \isaconst{lvnAr}\ {\isacharparenleft}{\kern0pt}\isaconst{lvgAnte}\ \isavar{Rv}\ {\isacharparenleft}{\kern0pt}\isaconst{lvgKU}\ \isavar{Rv}{\isacharparenright}{\kern0pt}\ {\isacharparenleft}{\kern0pt}\isaconst{lvgKH}\ \isavar{Rv}{\isacharparenright}{\kern0pt}{\isacharparenright}{\kern0pt}\ {\isacharparenleft}{\kern0pt}\isaconst{sri{\isacharunderscore}{\kern0pt}tab{\isachardot}{\kern0pt}sgf{\isacharunderscore}{\kern0pt}gfix}\ {\isacharbraceleft}{\kern0pt}{\isadigit{1}}{\isadigit{0}}{\isacharcomma}{\kern0pt}\ {\isadigit{1}}{\isadigit{1}}{\isacharbraceright}{\kern0pt}\ \isaconst{lvnAr}{\isacharparenright}{\kern0pt}\ {\isacharparenleft}{\kern0pt}{\isasymlambda}{\isacharunderscore}{\kern0pt}\ {\isacharunderscore}{\kern0pt}{\isachardot}{\kern0pt}\ {\isacharbrackleft}{\kern0pt}{\isacharbrackright}{\kern0pt}{\isacharparenright}{\kern0pt}{\isacharparenright}{\kern0pt}\ \isabound{{\isasymTheta}}\ \isabound{{\isasymphi}}{\isacharsemicolon}{\kern0pt}\ \isaconst{wft}\ \isabound{z}{\isacharsemicolon}{\kern0pt}\ \isaconst{prf{\isacharunderscore}{\kern0pt}derives{\isachardot}{\kern0pt}entails}\ {\isacharparenleft}{\kern0pt}\isaconst{sri{\isacharunderscore}{\kern0pt}host{\isachardot}{\kern0pt}sri{\isacharunderscore}{\kern0pt}derives}\ {\isacharbraceleft}{\kern0pt}{\isadigit{1}}{\isadigit{0}}{\isacharcomma}{\kern0pt}\ {\isadigit{1}}{\isadigit{1}}{\isacharbraceright}{\kern0pt}\ \isaconst{lvnAr}\ {\isacharparenleft}{\kern0pt}\isaconst{lvgAnte}\ \isavar{Rv}\ {\isacharparenleft}{\kern0pt}\isaconst{lvgKU}\ \isavar{Rv}{\isacharparenright}{\kern0pt}\ {\isacharparenleft}{\kern0pt}\isaconst{lvgKH}\ \isavar{Rv}{\isacharparenright}{\kern0pt}{\isacharparenright}{\kern0pt}\ {\isacharparenleft}{\kern0pt}\isaconst{sri{\isacharunderscore}{\kern0pt}tab{\isachardot}{\kern0pt}sgf{\isacharunderscore}{\kern0pt}gfix}\ {\isacharbraceleft}{\kern0pt}{\isadigit{1}}{\isadigit{0}}{\isacharcomma}{\kern0pt}\ {\isadigit{1}}{\isadigit{1}}{\isacharbraceright}{\kern0pt}\ \isaconst{lvnAr}{\isacharparenright}{\kern0pt}\ {\isacharparenleft}{\kern0pt}{\isasymlambda}{\isacharunderscore}{\kern0pt}\ {\isacharunderscore}{\kern0pt}{\isachardot}{\kern0pt}\ {\isacharbrackleft}{\kern0pt}{\isacharbrackright}{\kern0pt}{\isacharparenright}{\kern0pt}{\isacharparenright}{\kern0pt}\ \isabound{{\isasymTheta}}\ {\isacharparenleft}{\kern0pt}\isabound{z}\ \isactrlbold N{\isacharparenright}{\kern0pt}{\isacharsemicolon}{\kern0pt}\ \isaconst{prf{\isacharunderscore}{\kern0pt}derives{\isachardot}{\kern0pt}entails}\ {\isacharparenleft}{\kern0pt}\isaconst{sri{\isacharunderscore}{\kern0pt}host{\isachardot}{\kern0pt}sri{\isacharunderscore}{\kern0pt}derives}\ {\isacharbraceleft}{\kern0pt}{\isadigit{1}}{\isadigit{0}}{\isacharcomma}{\kern0pt}\ {\isadigit{1}}{\isadigit{1}}{\isacharbraceright}{\kern0pt}\ \isaconst{lvnAr}\ {\isacharparenleft}{\kern0pt}\isaconst{lvgAnte}\ \isavar{Rv}\ {\isacharparenleft}{\kern0pt}\isaconst{lvgKU}\ \isavar{Rv}{\isacharparenright}{\kern0pt}\ {\isacharparenleft}{\kern0pt}\isaconst{lvgKH}\ \isavar{Rv}{\isacharparenright}{\kern0pt}{\isacharparenright}{\kern0pt}\ {\isacharparenleft}{\kern0pt}\isaconst{sri{\isacharunderscore}{\kern0pt}tab{\isachardot}{\kern0pt}sgf{\isacharunderscore}{\kern0pt}gfix}\ {\isacharbraceleft}{\kern0pt}{\isadigit{1}}{\isadigit{0}}{\isacharcomma}{\kern0pt}\ {\isadigit{1}}{\isadigit{1}}{\isacharbraceright}{\kern0pt}\ \isaconst{lvnAr}{\isacharparenright}{\kern0pt}\ {\isacharparenleft}{\kern0pt}{\isasymlambda}{\isacharunderscore}{\kern0pt}\ {\isacharunderscore}{\kern0pt}{\isachardot}{\kern0pt}\ {\isacharbrackleft}{\kern0pt}{\isacharbrackright}{\kern0pt}{\isacharparenright}{\kern0pt}{\isacharparenright}{\kern0pt}\ \isabound{{\isasymTheta}}\ {\isacharparenleft}{\kern0pt}\isavar{P}\ \isactrlbold {\isasymcdot}\ \isaconst{trP}\ \isactrlbold {\isadigit{0}}\ {\isacharparenleft}{\kern0pt}\isaconst{mkAppS}\ \isavar{C}\ {\isacharparenleft}{\kern0pt}\isaconst{trNumC}\ \isabound{z}{\isacharparenright}{\kern0pt}{\isacharparenright}{\kern0pt}\ {\isacharparenleft}{\kern0pt}\isactrlbold n\isaconst{Suc}\ {\isadigit{0}}{\isacharparenright}{\kern0pt}{\isacharparenright}{\kern0pt}{\isasymrbrakk}\ {\isasymLongrightarrow}\ \isaconst{prf{\isacharunderscore}{\kern0pt}derives{\isachardot}{\kern0pt}entails}\ {\isacharparenleft}{\kern0pt}\isaconst{sri{\isacharunderscore}{\kern0pt}host{\isachardot}{\kern0pt}sri{\isacharunderscore}{\kern0pt}derives}\ {\isacharbraceleft}{\kern0pt}{\isadigit{1}}{\isadigit{0}}{\isacharcomma}{\kern0pt}\ {\isadigit{1}}{\isadigit{1}}{\isacharbraceright}{\kern0pt}\ \isaconst{lvnAr}\ {\isacharparenleft}{\kern0pt}\isaconst{lvgAnte}\ \isavar{Rv}\ {\isacharparenleft}{\kern0pt}\isaconst{lvgKU}\ \isavar{Rv}{\isacharparenright}{\kern0pt}\ {\isacharparenleft}{\kern0pt}\isaconst{lvgKH}\ \isavar{Rv}{\isacharparenright}{\kern0pt}{\isacharparenright}{\kern0pt}\ {\isacharparenleft}{\kern0pt}\isaconst{sri{\isacharunderscore}{\kern0pt}tab{\isachardot}{\kern0pt}sgf{\isacharunderscore}{\kern0pt}gfix}\ {\isacharbraceleft}{\kern0pt}{\isadigit{1}}{\isadigit{0}}{\isacharcomma}{\kern0pt}\ {\isadigit{1}}{\isadigit{1}}{\isacharbraceright}{\kern0pt}\ \isaconst{lvnAr}{\isacharparenright}{\kern0pt}\ {\isacharparenleft}{\kern0pt}{\isasymlambda}{\isacharunderscore}{\kern0pt}\ {\isacharunderscore}{\kern0pt}{\isachardot}{\kern0pt}\ {\isacharbrackleft}{\kern0pt}{\isacharbrackright}{\kern0pt}{\isacharparenright}{\kern0pt}{\isacharparenright}{\kern0pt}\ \isabound{{\isasymTheta}}\ {\isacharparenleft}{\kern0pt}\isavar{R}\ \isactrlbold {\isasymcdot}\ \isabound{z}{\isacharparenright}{\kern0pt}{\isacharsemicolon}{\kern0pt}\ {\isasymAnd}\isabound{{\isasymTheta}}\ \isabound{v}{\isachardot}{\kern0pt}\ {\isasymlbrakk}\isaconst{wfcW}\ {\isacharparenleft}{\kern0pt}\isaconst{wftx}\ {\isacharbraceleft}{\kern0pt}{\isadigit{1}}{\isadigit{0}}{\isacharcomma}{\kern0pt}\ {\isadigit{1}}{\isadigit{1}}{\isacharbraceright}{\kern0pt}{\isacharparenright}{\kern0pt}\ \isabound{{\isasymTheta}}{\isacharsemicolon}{\kern0pt}\ {\isasymAnd}\isabound{{\isasymphi}}{\isachardot}{\kern0pt}\ \isaconst{prf{\isacharunderscore}{\kern0pt}derives{\isachardot}{\kern0pt}entails}\ {\isacharparenleft}{\kern0pt}\isaconst{sri{\isacharunderscore}{\kern0pt}host{\isachardot}{\kern0pt}sri{\isacharunderscore}{\kern0pt}derives}\ {\isacharbraceleft}{\kern0pt}{\isadigit{1}}{\isadigit{0}}{\isacharcomma}{\kern0pt}\ {\isadigit{1}}{\isadigit{1}}{\isacharbraceright}{\kern0pt}\ \isaconst{lvnAr}\ {\isacharparenleft}{\kern0pt}\isaconst{lvgAnte}\ \isavar{Rv}\ {\isacharparenleft}{\kern0pt}\isaconst{lvgKU}\ \isavar{Rv}{\isacharparenright}{\kern0pt}\ {\isacharparenleft}{\kern0pt}\isaconst{lvgKH}\ \isavar{Rv}{\isacharparenright}{\kern0pt}{\isacharparenright}{\kern0pt}\ {\isacharparenleft}{\kern0pt}\isaconst{sri{\isacharunderscore}{\kern0pt}tab{\isachardot}{\kern0pt}sgf{\isacharunderscore}{\kern0pt}gfix}\ {\isacharbraceleft}{\kern0pt}{\isadigit{1}}{\isadigit{0}}{\isacharcomma}{\kern0pt}\ {\isadigit{1}}{\isadigit{1}}{\isacharbraceright}{\kern0pt}\ \isaconst{lvnAr}{\isacharparenright}{\kern0pt}\ {\isacharparenleft}{\kern0pt}{\isasymlambda}{\isacharunderscore}{\kern0pt}\ {\isacharunderscore}{\kern0pt}{\isachardot}{\kern0pt}\ {\isacharbrackleft}{\kern0pt}{\isacharbrackright}{\kern0pt}{\isacharparenright}{\kern0pt}{\isacharparenright}{\kern0pt}\ \isavar{{\isasymDelta}}\ \isabound{{\isasymphi}}\ {\isasymLongrightarrow}\ \isaconst{prf{\isacharunderscore}{\kern0pt}derives{\isachardot}{\kern0pt}entails}\ {\isacharparenleft}{\kern0pt}\isaconst{sri{\isacharunderscore}{\kern0pt}host{\isachardot}{\kern0pt}sri{\isacharunderscore}{\kern0pt}derives}\ {\isacharbraceleft}{\kern0pt}{\isadigit{1}}{\isadigit{0}}{\isacharcomma}{\kern0pt}\ {\isadigit{1}}{\isadigit{1}}{\isacharbraceright}{\kern0pt}\ \isaconst{lvnAr}\ {\isacharparenleft}{\kern0pt}\isaconst{lvgAnte}\ \isavar{Rv}\ {\isacharparenleft}{\kern0pt}\isaconst{lvgKU}\ \isavar{Rv}{\isacharparenright}{\kern0pt}\ {\isacharparenleft}{\kern0pt}\isaconst{lvgKH}\ \isavar{Rv}{\isacharparenright}{\kern0pt}{\isacharparenright}{\kern0pt}\ {\isacharparenleft}{\kern0pt}\isaconst{sri{\isacharunderscore}{\kern0pt}tab{\isachardot}{\kern0pt}sgf{\isacharunderscore}{\kern0pt}gfix}\ {\isacharbraceleft}{\kern0pt}{\isadigit{1}}{\isadigit{0}}{\isacharcomma}{\kern0pt}\ {\isadigit{1}}{\isadigit{1}}{\isacharbraceright}{\kern0pt}\ \isaconst{lvnAr}{\isacharparenright}{\kern0pt}\ {\isacharparenleft}{\kern0pt}{\isasymlambda}{\isacharunderscore}{\kern0pt}\ {\isacharunderscore}{\kern0pt}{\isachardot}{\kern0pt}\ {\isacharbrackleft}{\kern0pt}{\isacharbrackright}{\kern0pt}{\isacharparenright}{\kern0pt}{\isacharparenright}{\kern0pt}\ \isabound{{\isasymTheta}}\ \isabound{{\isasymphi}}{\isacharsemicolon}{\kern0pt}\ \isaconst{wft}\ \isabound{v}{\isacharsemicolon}{\kern0pt}\ \isaconst{prf{\isacharunderscore}{\kern0pt}derives{\isachardot}{\kern0pt}entails}\ {\isacharparenleft}{\kern0pt}\isaconst{sri{\isacharunderscore}{\kern0pt}host{\isachardot}{\kern0pt}sri{\isacharunderscore}{\kern0pt}derives}\ {\isacharbraceleft}{\kern0pt}{\isadigit{1}}{\isadigit{0}}{\isacharcomma}{\kern0pt}\ {\isadigit{1}}{\isadigit{1}}{\isacharbraceright}{\kern0pt}\ \isaconst{lvnAr}\ {\isacharparenleft}{\kern0pt}\isaconst{lvgAnte}\ \isavar{Rv}\ {\isacharparenleft}{\kern0pt}\isaconst{lvgKU}\ \isavar{Rv}{\isacharparenright}{\kern0pt}\ {\isacharparenleft}{\kern0pt}\isaconst{lvgKH}\ \isavar{Rv}{\isacharparenright}{\kern0pt}{\isacharparenright}{\kern0pt}\ {\isacharparenleft}{\kern0pt}\isaconst{sri{\isacharunderscore}{\kern0pt}tab{\isachardot}{\kern0pt}sgf{\isacharunderscore}{\kern0pt}gfix}\ {\isacharbraceleft}{\kern0pt}{\isadigit{1}}{\isadigit{0}}{\isacharcomma}{\kern0pt}\ {\isadigit{1}}{\isadigit{1}}{\isacharbraceright}{\kern0pt}\ \isaconst{lvnAr}{\isacharparenright}{\kern0pt}\ {\isacharparenleft}{\kern0pt}{\isasymlambda}{\isacharunderscore}{\kern0pt}\ {\isacharunderscore}{\kern0pt}{\isachardot}{\kern0pt}\ {\isacharbrackleft}{\kern0pt}{\isacharbrackright}{\kern0pt}{\isacharparenright}{\kern0pt}{\isacharparenright}{\kern0pt}\ \isabound{{\isasymTheta}}\ {\isacharparenleft}{\kern0pt}\isabound{v}\ \isactrlbold N{\isacharparenright}{\kern0pt}{\isacharsemicolon}{\kern0pt}\ \isaconst{prf{\isacharunderscore}{\kern0pt}derives{\isachardot}{\kern0pt}entails}\ {\isacharparenleft}{\kern0pt}\isaconst{sri{\isacharunderscore}{\kern0pt}host{\isachardot}{\kern0pt}sri{\isacharunderscore}{\kern0pt}derives}\ {\isacharbraceleft}{\kern0pt}{\isadigit{1}}{\isadigit{0}}{\isacharcomma}{\kern0pt}\ {\isadigit{1}}{\isadigit{1}}{\isacharbraceright}{\kern0pt}\ \isaconst{lvnAr}\ {\isacharparenleft}{\kern0pt}\isaconst{lvgAnte}\ \isavar{Rv}\ {\isacharparenleft}{\kern0pt}\isaconst{lvgKU}\ \isavar{Rv}{\isacharparenright}{\kern0pt}\ {\isacharparenleft}{\kern0pt}\isaconst{lvgKH}\ \isavar{Rv}{\isacharparenright}{\kern0pt}{\isacharparenright}{\kern0pt}\ {\isacharparenleft}{\kern0pt}\isaconst{sri{\isacharunderscore}{\kern0pt}tab{\isachardot}{\kern0pt}sgf{\isacharunderscore}{\kern0pt}gfix}\ {\isacharbraceleft}{\kern0pt}{\isadigit{1}}{\isadigit{0}}{\isacharcomma}{\kern0pt}\ {\isadigit{1}}{\isadigit{1}}{\isacharbraceright}{\kern0pt}\ \isaconst{lvnAr}{\isacharparenright}{\kern0pt}\ {\isacharparenleft}{\kern0pt}{\isasymlambda}{\isacharunderscore}{\kern0pt}\ {\isacharunderscore}{\kern0pt}{\isachardot}{\kern0pt}\ {\isacharbrackleft}{\kern0pt}{\isacharbrackright}{\kern0pt}{\isacharparenright}{\kern0pt}{\isacharparenright}{\kern0pt}\ \isabound{{\isasymTheta}}\ {\isacharparenleft}{\kern0pt}\isavar{Rv}\ \isactrlbold {\isasymcdot}\ \isabound{v}\ \isactrlbold {\isasymcdot}\ \isavar{u}{\isacharparenright}{\kern0pt}{\isasymrbrakk}\ {\isasymLongrightarrow}\ \isaconst{prf{\isacharunderscore}{\kern0pt}derives{\isachardot}{\kern0pt}entails}\ {\isacharparenleft}{\kern0pt}\isaconst{sri{\isacharunderscore}{\kern0pt}host{\isachardot}{\kern0pt}sri{\isacharunderscore}{\kern0pt}derives}\ {\isacharbraceleft}{\kern0pt}{\isadigit{1}}{\isadigit{0}}{\isacharcomma}{\kern0pt}\ {\isadigit{1}}{\isadigit{1}}{\isacharbraceright}{\kern0pt}\ \isaconst{lvnAr}\ {\isacharparenleft}{\kern0pt}\isaconst{lvgAnte}\ \isavar{Rv}\ {\isacharparenleft}{\kern0pt}\isaconst{lvgKU}\ \isavar{Rv}{\isacharparenright}{\kern0pt}\ {\isacharparenleft}{\kern0pt}\isaconst{lvgKH}\ \isavar{Rv}{\isacharparenright}{\kern0pt}{\isacharparenright}{\kern0pt}\ {\isacharparenleft}{\kern0pt}\isaconst{sri{\isacharunderscore}{\kern0pt}tab{\isachardot}{\kern0pt}sgf{\isacharunderscore}{\kern0pt}gfix}\ {\isacharbraceleft}{\kern0pt}{\isadigit{1}}{\isadigit{0}}{\isacharcomma}{\kern0pt}\ {\isadigit{1}}{\isadigit{1}}{\isacharbraceright}{\kern0pt}\ \isaconst{lvnAr}{\isacharparenright}{\kern0pt}\ {\isacharparenleft}{\kern0pt}{\isasymlambda}{\isacharunderscore}{\kern0pt}\ {\isacharunderscore}{\kern0pt}{\isachardot}{\kern0pt}\ {\isacharbrackleft}{\kern0pt}{\isacharbrackright}{\kern0pt}{\isacharparenright}{\kern0pt}{\isacharparenright}{\kern0pt}\ \isabound{{\isasymTheta}}\ {\isacharparenleft}{\kern0pt}\isaconst{bsub}\ \isabound{v}\ {\isacharparenleft}{\kern0pt}\isaconst{lvw{\isacharunderscore}{\kern0pt}Mg}\ \isavar{Rv}{\isacharparenright}{\kern0pt}{\isacharparenright}{\kern0pt}{\isacharsemicolon}{\kern0pt}\ \isaconst{wfcW}\ {\isacharparenleft}{\kern0pt}\isaconst{wftx}\ {\isacharbraceleft}{\kern0pt}{\isadigit{1}}{\isadigit{0}}{\isacharcomma}{\kern0pt}\ {\isadigit{1}}{\isadigit{1}}{\isacharbraceright}{\kern0pt}{\isacharparenright}{\kern0pt}\ \isavar{{\isasymDelta}}{\isacharsemicolon}{\kern0pt}\ \isaconst{wft}\ \isavar{w}{\isacharsemicolon}{\kern0pt}\ \isaconst{wft}\ \isavar{x}{\isacharsemicolon}{\kern0pt}\ \isaconst{wft}\ \isavar{y}{\isacharsemicolon}{\kern0pt}\ \isaconst{prf{\isacharunderscore}{\kern0pt}derives{\isachardot}{\kern0pt}entails}\ {\isacharparenleft}{\kern0pt}\isaconst{sri{\isacharunderscore}{\kern0pt}host{\isachardot}{\kern0pt}sri{\isacharunderscore}{\kern0pt}derives}\ {\isacharbraceleft}{\kern0pt}{\isadigit{1}}{\isadigit{0}}{\isacharcomma}{\kern0pt}\ {\isadigit{1}}{\isadigit{1}}{\isacharbraceright}{\kern0pt}\ \isaconst{lvnAr}\ {\isacharparenleft}{\kern0pt}\isaconst{lvgAnte}\ \isavar{Rv}\ {\isacharparenleft}{\kern0pt}\isaconst{lvgKU}\ \isavar{Rv}{\isacharparenright}{\kern0pt}\ {\isacharparenleft}{\kern0pt}\isaconst{lvgKH}\ \isavar{Rv}{\isacharparenright}{\kern0pt}{\isacharparenright}{\kern0pt}\ {\isacharparenleft}{\kern0pt}\isaconst{sri{\isacharunderscore}{\kern0pt}tab{\isachardot}{\kern0pt}sgf{\isacharunderscore}{\kern0pt}gfix}\ {\isacharbraceleft}{\kern0pt}{\isadigit{1}}{\isadigit{0}}{\isacharcomma}{\kern0pt}\ {\isadigit{1}}{\isadigit{1}}{\isacharbraceright}{\kern0pt}\ \isaconst{lvnAr}{\isacharparenright}{\kern0pt}\ {\isacharparenleft}{\kern0pt}{\isasymlambda}{\isacharunderscore}{\kern0pt}\ {\isacharunderscore}{\kern0pt}{\isachardot}{\kern0pt}\ {\isacharbrackleft}{\kern0pt}{\isacharbrackright}{\kern0pt}{\isacharparenright}{\kern0pt}{\isacharparenright}{\kern0pt}\ \isavar{{\isasymDelta}}\ {\isacharparenleft}{\kern0pt}\isavar{w}\ \isactrlbold N{\isacharparenright}{\kern0pt}{\isacharsemicolon}{\kern0pt}\ \isaconst{prf{\isacharunderscore}{\kern0pt}derives{\isachardot}{\kern0pt}entails}\ {\isacharparenleft}{\kern0pt}\isaconst{sri{\isacharunderscore}{\kern0pt}host{\isachardot}{\kern0pt}sri{\isacharunderscore}{\kern0pt}derives}\ {\isacharbraceleft}{\kern0pt}{\isadigit{1}}{\isadigit{0}}{\isacharcomma}{\kern0pt}\ {\isadigit{1}}{\isadigit{1}}{\isacharbraceright}{\kern0pt}\ \isaconst{lvnAr}\ {\isacharparenleft}{\kern0pt}\isaconst{lvgAnte}\ \isavar{Rv}\ {\isacharparenleft}{\kern0pt}\isaconst{lvgKU}\ \isavar{Rv}{\isacharparenright}{\kern0pt}\ {\isacharparenleft}{\kern0pt}\isaconst{lvgKH}\ \isavar{Rv}{\isacharparenright}{\kern0pt}{\isacharparenright}{\kern0pt}\ {\isacharparenleft}{\kern0pt}\isaconst{sri{\isacharunderscore}{\kern0pt}tab{\isachardot}{\kern0pt}sgf{\isacharunderscore}{\kern0pt}gfix}\ {\isacharbraceleft}{\kern0pt}{\isadigit{1}}{\isadigit{0}}{\isacharcomma}{\kern0pt}\ {\isadigit{1}}{\isadigit{1}}{\isacharbraceright}{\kern0pt}\ \isaconst{lvnAr}{\isacharparenright}{\kern0pt}\ {\isacharparenleft}{\kern0pt}{\isasymlambda}{\isacharunderscore}{\kern0pt}\ {\isacharunderscore}{\kern0pt}{\isachardot}{\kern0pt}\ {\isacharbrackleft}{\kern0pt}{\isacharbrackright}{\kern0pt}{\isacharparenright}{\kern0pt}{\isacharparenright}{\kern0pt}\ \isavar{{\isasymDelta}}\ {\isacharparenleft}{\kern0pt}\isavar{x}\ \isactrlbold N{\isacharparenright}{\kern0pt}{\isacharsemicolon}{\kern0pt}\ \isaconst{prf{\isacharunderscore}{\kern0pt}derives{\isachardot}{\kern0pt}entails}\ {\isacharparenleft}{\kern0pt}\isaconst{sri{\isacharunderscore}{\kern0pt}host{\isachardot}{\kern0pt}sri{\isacharunderscore}{\kern0pt}derives}\ {\isacharbraceleft}{\kern0pt}{\isadigit{1}}{\isadigit{0}}{\isacharcomma}{\kern0pt}\ {\isadigit{1}}{\isadigit{1}}{\isacharbraceright}{\kern0pt}\ \isaconst{lvnAr}\ {\isacharparenleft}{\kern0pt}\isaconst{lvgAnte}\ \isavar{Rv}\ {\isacharparenleft}{\kern0pt}\isaconst{lvgKU}\ \isavar{Rv}{\isacharparenright}{\kern0pt}\ {\isacharparenleft}{\kern0pt}\isaconst{lvgKH}\ \isavar{Rv}{\isacharparenright}{\kern0pt}{\isacharparenright}{\kern0pt}\ {\isacharparenleft}{\kern0pt}\isaconst{sri{\isacharunderscore}{\kern0pt}tab{\isachardot}{\kern0pt}sgf{\isacharunderscore}{\kern0pt}gfix}\ {\isacharbraceleft}{\kern0pt}{\isadigit{1}}{\isadigit{0}}{\isacharcomma}{\kern0pt}\ {\isadigit{1}}{\isadigit{1}}{\isacharbraceright}{\kern0pt}\ \isaconst{lvnAr}{\isacharparenright}{\kern0pt}\ {\isacharparenleft}{\kern0pt}{\isasymlambda}{\isacharunderscore}{\kern0pt}\ {\isacharunderscore}{\kern0pt}{\isachardot}{\kern0pt}\ {\isacharbrackleft}{\kern0pt}{\isacharbrackright}{\kern0pt}{\isacharparenright}{\kern0pt}{\isacharparenright}{\kern0pt}\ \isavar{{\isasymDelta}}\ {\isacharparenleft}{\kern0pt}\isavar{y}\ \isactrlbold N{\isacharparenright}{\kern0pt}{\isacharsemicolon}{\kern0pt}\ \isaconst{prf{\isacharunderscore}{\kern0pt}derives{\isachardot}{\kern0pt}entails}\ {\isacharparenleft}{\kern0pt}\isaconst{sri{\isacharunderscore}{\kern0pt}host{\isachardot}{\kern0pt}sri{\isacharunderscore}{\kern0pt}derives}\ {\isacharbraceleft}{\kern0pt}{\isadigit{1}}{\isadigit{0}}{\isacharcomma}{\kern0pt}\ {\isadigit{1}}{\isadigit{1}}{\isacharbraceright}{\kern0pt}\ \isaconst{lvnAr}\ {\isacharparenleft}{\kern0pt}\isaconst{lvgAnte}\ \isavar{Rv}\ {\isacharparenleft}{\kern0pt}\isaconst{lvgKU}\ \isavar{Rv}{\isacharparenright}{\kern0pt}\ {\isacharparenleft}{\kern0pt}\isaconst{lvgKH}\ \isavar{Rv}{\isacharparenright}{\kern0pt}{\isacharparenright}{\kern0pt}\ {\isacharparenleft}{\kern0pt}\isaconst{sri{\isacharunderscore}{\kern0pt}tab{\isachardot}{\kern0pt}sgf{\isacharunderscore}{\kern0pt}gfix}\ {\isacharbraceleft}{\kern0pt}{\isadigit{1}}{\isadigit{0}}{\isacharcomma}{\kern0pt}\ {\isadigit{1}}{\isadigit{1}}{\isacharbraceright}{\kern0pt}\ \isaconst{lvnAr}{\isacharparenright}{\kern0pt}\ {\isacharparenleft}{\kern0pt}{\isasymlambda}{\isacharunderscore}{\kern0pt}\ {\isacharunderscore}{\kern0pt}{\isachardot}{\kern0pt}\ {\isacharbrackleft}{\kern0pt}{\isacharbrackright}{\kern0pt}{\isacharparenright}{\kern0pt}{\isacharparenright}{\kern0pt}\ \isavar{{\isasymDelta}}\ {\isacharparenleft}{\kern0pt}\isaconst{trEnvP}\ \isavar{P}\ {\isacharparenleft}{\kern0pt}\isaconst{trP}\ \isactrlbold {\isadigit{0}}\ {\isacharparenleft}{\kern0pt}\isaconst{lvpRcO}\ \isavar{C}\ \isavar{w}\ \isavar{x}\ \isavar{y}{\isacharparenright}{\kern0pt}\ {\isacharparenleft}{\kern0pt}\isactrlbold n\isaconst{Suc}\ {\isadigit{0}}{\isacharparenright}{\kern0pt}{\isacharparenright}{\kern0pt}\ {\isasymdownharpoonleft}\ \isaconst{disjL}\ {\isacharparenleft}{\kern0pt}\isaconst{trClauses}\ {\isacharat}{\kern0pt}\ \isaconst{c{\isadigit{3}}xExt}\ {\isacharparenleft}{\kern0pt}\isaconst{lvgS}\ \isavar{Rv}\ {\isacharparenleft}{\kern0pt}\isaconst{lvgKU}\ \isavar{Rv}{\isacharparenright}{\kern0pt}\ {\isacharparenleft}{\kern0pt}\isaconst{lvgKH}\ \isavar{Rv}{\isacharparenright}{\kern0pt}\ {\isacharparenleft}{\kern0pt}\isaconst{lift}\ {\isadigit{0}}\ {\isadigit{1}}{\isadigit{3}}\ \isavar{u}{\isacharparenright}{\kern0pt}\ {\isacharparenleft}{\kern0pt}\isaconst{lift}\ {\isadigit{0}}\ {\isadigit{1}}{\isadigit{6}}\ \isavar{u}{\isacharparenright}{\kern0pt}{\isacharparenright}{\kern0pt}{\isacharparenright}{\kern0pt}{\isacharparenright}{\kern0pt}{\isasymrbrakk}\ {\isasymLongrightarrow}\ \isaconst{prf{\isacharunderscore}{\kern0pt}derives{\isachardot}{\kern0pt}entails}\ {\isacharparenleft}{\kern0pt}\isaconst{sri{\isacharunderscore}{\kern0pt}host{\isachardot}{\kern0pt}sri{\isacharunderscore}{\kern0pt}derives}\ {\isacharbraceleft}{\kern0pt}{\isadigit{1}}{\isadigit{0}}{\isacharcomma}{\kern0pt}\ {\isadigit{1}}{\isadigit{1}}{\isacharbraceright}{\kern0pt}\ \isaconst{lvnAr}\ {\isacharparenleft}{\kern0pt}\isaconst{lvgAnte}\ \isavar{Rv}\ {\isacharparenleft}{\kern0pt}\isaconst{lvgKU}\ \isavar{Rv}{\isacharparenright}{\kern0pt}\ {\isacharparenleft}{\kern0pt}\isaconst{lvgKH}\ \isavar{Rv}{\isacharparenright}{\kern0pt}{\isacharparenright}{\kern0pt}\ {\isacharparenleft}{\kern0pt}\isaconst{sri{\isacharunderscore}{\kern0pt}tab{\isachardot}{\kern0pt}sgf{\isacharunderscore}{\kern0pt}gfix}\ {\isacharbraceleft}{\kern0pt}{\isadigit{1}}{\isadigit{0}}{\isacharcomma}{\kern0pt}\ {\isadigit{1}}{\isadigit{1}}{\isacharbraceright}{\kern0pt}\ \isaconst{lvnAr}{\isacharparenright}{\kern0pt}\ {\isacharparenleft}{\kern0pt}{\isasymlambda}{\isacharunderscore}{\kern0pt}\ {\isacharunderscore}{\kern0pt}{\isachardot}{\kern0pt}\ {\isacharbrackleft}{\kern0pt}{\isacharbrackright}{\kern0pt}{\isacharparenright}{\kern0pt}{\isacharparenright}{\kern0pt}\ \isavar{{\isasymDelta}}\ {\isacharparenleft}{\kern0pt}\isaconst{c{\isadigit{3}}xF}\ {\isadigit{1}}{\isadigit{0}}\ {\isacharbrackleft}{\kern0pt}\isavar{w}{\isacharcomma}{\kern0pt}\ \isavar{x}{\isacharbrackright}{\kern0pt}\ {\isacharparenleft}{\kern0pt}\isavar{R}\ \isactrlbold {\isasymcdot}\ \isavar{y}{\isacharparenright}{\kern0pt}{\isacharparenright}{\kern0pt}}%
}%
\SNIP{SIGA-Paper-Statements:thm:tcs-set-all+1-0}{%
\isakeywordONE{thm}\isamarkupfalse%
\ tcs{\isacharunderscore}{\kern0pt}set{\isacharunderscore}{\kern0pt}all%
\isanewline%
}%
\SNIP{SIGA-Paper-Statements:thm:tcs-set-all+1-1}{%
\isa{{\isasymlbrakk}\isaconst{lvg}\ \isavar{Rv}\ \isavar{Ltv}\ \isavar{Dv}{\isacharsemicolon}{\kern0pt}\ \isaconst{wfcW}\ {\isacharparenleft}{\kern0pt}\isaconst{wftx}\ {\isacharbraceleft}{\kern0pt}{\isadigit{1}}{\isadigit{0}}{\isacharcomma}{\kern0pt}\ {\isadigit{1}}{\isadigit{1}}{\isacharbraceright}{\kern0pt}{\isacharparenright}{\kern0pt}\ \isavar{{\isasymGamma}}{\isasymrbrakk}\ {\isasymLongrightarrow}\ \isaconst{prf{\isacharunderscore}{\kern0pt}derives{\isachardot}{\kern0pt}entails}\ {\isacharparenleft}{\kern0pt}\isaconst{sri{\isacharunderscore}{\kern0pt}host{\isachardot}{\kern0pt}sri{\isacharunderscore}{\kern0pt}derives}\ {\isacharbraceleft}{\kern0pt}{\isadigit{1}}{\isadigit{0}}{\isacharcomma}{\kern0pt}\ {\isadigit{1}}{\isadigit{1}}{\isacharbraceright}{\kern0pt}\ \isaconst{lvnAr}\ {\isacharparenleft}{\kern0pt}\isaconst{lvgAnte}\ \isavar{Rv}\ {\isacharparenleft}{\kern0pt}\isaconst{lvgKU}\ \isavar{Rv}{\isacharparenright}{\kern0pt}\ {\isacharparenleft}{\kern0pt}\isaconst{lvgKH}\ \isavar{Rv}{\isacharparenright}{\kern0pt}{\isacharparenright}{\kern0pt}\ {\isacharparenleft}{\kern0pt}\isaconst{sri{\isacharunderscore}{\kern0pt}tab{\isachardot}{\kern0pt}sgf{\isacharunderscore}{\kern0pt}gfix}\ {\isacharbraceleft}{\kern0pt}{\isadigit{1}}{\isadigit{0}}{\isacharcomma}{\kern0pt}\ {\isadigit{1}}{\isadigit{1}}{\isacharbraceright}{\kern0pt}\ \isaconst{lvnAr}{\isacharparenright}{\kern0pt}\ {\isacharparenleft}{\kern0pt}{\isasymlambda}{\isacharunderscore}{\kern0pt}\ {\isacharunderscore}{\kern0pt}{\isachardot}{\kern0pt}\ {\isacharbrackleft}{\kern0pt}{\isacharbrackright}{\kern0pt}{\isacharparenright}{\kern0pt}{\isacharparenright}{\kern0pt}\ \isavar{{\isasymGamma}}\ {\isacharparenleft}{\kern0pt}\isactrlbold A\ \isactrlbold {\isasymcdot}\ {\isacharparenleft}{\kern0pt}\isactrlbold {\isasymlambda}\isaconst{tc{\isadigit{0}}{\isacharunderscore}{\kern0pt}Set}\ {\isacharparenleft}{\kern0pt}\isaconst{tc{\isadigit{0}}{\isacharunderscore}{\kern0pt}tc}\ \isactrlbold v\isactrlsub {\isadigit{0}}\ \isaconst{tc{\isadigit{0}}{\isacharunderscore}{\kern0pt}cS}{\isacharparenright}{\kern0pt}{\isacharparenright}{\kern0pt}{\isacharparenright}{\kern0pt}}%
}%
\SNIP{SIGA-Paper-Statements:context:sri-tab-re+10-0}{%
\isakeywordONE{context}\isamarkupfalse%
\ sri{\isacharunderscore}{\kern0pt}tab{\isacharunderscore}{\kern0pt}re%
}%
\SNIP{SIGA-Paper-Statements:thm:hgt-ix-ex+1-0}{%
\isakeywordONE{thm}\isamarkupfalse%
\ hgt{\isacharunderscore}{\kern0pt}ix{\isacharunderscore}{\kern0pt}ex%
\isanewline%
}%
\SNIP{SIGA-Paper-Statements:thm:hgt-ix-ex+1-1}{%
\isa{\isaconst{sri{\isacharunderscore}{\kern0pt}tab{\isacharunderscore}{\kern0pt}re}\ \isavar{slt}\ \isavar{sR}\ \isavar{E}\ \isavar{ar}\ \isavar{lv}\ \isavar{ante}\ \isavar{arC}\ \isavar{anteC}\ {\isasymLongrightarrow}\ {\isasymexists}\isabound{Mi}\ \isabound{Ar}\ \isabound{Tm}{\isachardot}{\kern0pt}\ \isaconst{c{\isadigit{3}}x{\isacharunderscore}{\kern0pt}ix}\ \isavar{slt}\ \isavar{sR}\ \isavar{E}\ \isavar{ar}\ \isavar{lv}\ \isavar{ante}\ \isabound{Mi}\ \isabound{Ar}\ \isabound{Tm}}%
}%
\SNIP{SIGA-Paper-Statements:context:sri-tab-rev+5-0}{%
\isakeywordONE{context}\isamarkupfalse%
\ sri{\isacharunderscore}{\kern0pt}tab{\isacharunderscore}{\kern0pt}rev%
}%
\SNIP{SIGA-Paper-Statements:thm:hgt-goedel2-ix+1-0}{%
\isakeywordONE{thm}\isamarkupfalse%
\ hgt{\isacharunderscore}{\kern0pt}goedel{\isadigit{2}}{\isacharunderscore}{\kern0pt}ix%
\isanewline%
}%
\SNIP{SIGA-Paper-Statements:thm:hgt-goedel2-ix+1-1}{%
\isa{{\isasymlbrakk}\isaconst{sri{\isacharunderscore}{\kern0pt}tab{\isacharunderscore}{\kern0pt}rev}\ \isavar{slt}\ \isavar{sR}\ \isavar{E}\ \isavar{ar}\ \isavar{lv}\ \isavar{ante}\ \isavar{arC}\ \isavar{anteC}{\isacharsemicolon}{\kern0pt}\ \isaconst{c{\isadigit{3}}x{\isacharunderscore}{\kern0pt}ix}\ \isavar{slt}\ \isavar{sR}\ \isavar{E}\ \isavar{ar}\ \isavar{lv}\ \isavar{ante}\ \isavar{Mi}\ \isavar{Ar}\ \isavar{Tm}{\isasymrbrakk}\ {\isasymLongrightarrow}\ {\isasymnot}\ \isaconst{prf{\isacharunderscore}{\kern0pt}derives{\isachardot}{\kern0pt}entails}\ {\isacharparenleft}{\kern0pt}\isaconst{sri{\isacharunderscore}{\kern0pt}host{\isachardot}{\kern0pt}sri{\isacharunderscore}{\kern0pt}derives}\ \isavar{E}\ \isavar{ar}\ \isavar{ante}\ {\isacharparenleft}{\kern0pt}\isaconst{sri{\isacharunderscore}{\kern0pt}tab{\isachardot}{\kern0pt}sgf{\isacharunderscore}{\kern0pt}gfix}\ \isavar{E}\ \isavar{ar}{\isacharparenright}{\kern0pt}\ {\isacharparenleft}{\kern0pt}{\isasymlambda}{\isacharunderscore}{\kern0pt}\ {\isacharunderscore}{\kern0pt}{\isachardot}{\kern0pt}\ {\isacharbrackleft}{\kern0pt}{\isacharbrackright}{\kern0pt}{\isacharparenright}{\kern0pt}{\isacharparenright}{\kern0pt}\ {\isasymemptyset}\ {\isacharparenleft}{\kern0pt}\isactrlbold A\ \isactrlbold {\isasymcdot}\ {\isacharparenleft}{\kern0pt}\isactrlbold {\isasymlambda}{\isacharparenleft}{\kern0pt}\isactrlbold {\isasymnot}\isaconst{iChkD}\ {\isacharparenleft}{\kern0pt}\isaconst{drvChkIdxG}\ {\isacharparenleft}{\kern0pt}\isaconst{hostL}\ \isavar{Mi}\ \isavar{Ar}\ \isavar{Tm}\ {\isacharparenleft}{\kern0pt}\isaconst{hostLx}\ \isavar{Mi}\ {\isacharparenleft}{\kern0pt}\isaconst{chkGfixXIdx}\ {\isacharparenleft}{\kern0pt}\isaconst{miG}\ \isavar{Mi}{\isacharparenright}{\kern0pt}\ \isavar{Ar}\ {\isacharparenleft}{\kern0pt}\isaconst{wftXdIdx}\ {\isacharparenleft}{\kern0pt}\isaconst{miG}\ \isavar{Mi}{\isacharparenright}{\kern0pt}{\isacharparenright}{\kern0pt}{\isacharparenright}{\kern0pt}{\isacharparenright}{\kern0pt}{\isacharparenright}{\kern0pt}{\isacharparenright}{\kern0pt}\ \isactrlbold v\isactrlsub {\isadigit{0}}\ \isaconst{cEq{\isadigit{0}}{\isadigit{1}}}{\isacharparenright}{\kern0pt}{\isacharparenright}{\kern0pt}{\isacharparenright}{\kern0pt}\ {\isasymand}\ {\isacharparenleft}{\kern0pt}{\isasymforall}\isabound{P}\ \isabound{c}{\isachardot}{\kern0pt}\ {\isacharparenleft}{\kern0pt}{\isasymemptyset}\ {\isasymturnstile}\ \isaconst{iChkD}\ {\isacharparenleft}{\kern0pt}\isaconst{drvChkIdxG}\ {\isacharparenleft}{\kern0pt}\isaconst{hostL}\ \isavar{Mi}\ \isavar{Ar}\ \isavar{Tm}\ {\isacharparenleft}{\kern0pt}\isaconst{hostLx}\ \isavar{Mi}\ {\isacharparenleft}{\kern0pt}\isaconst{chkGfixXIdx}\ {\isacharparenleft}{\kern0pt}\isaconst{miG}\ \isavar{Mi}{\isacharparenright}{\kern0pt}\ \isavar{Ar}\ {\isacharparenleft}{\kern0pt}\isaconst{wftXdIdx}\ {\isacharparenleft}{\kern0pt}\isaconst{miG}\ \isavar{Mi}{\isacharparenright}{\kern0pt}{\isacharparenright}{\kern0pt}{\isacharparenright}{\kern0pt}{\isacharparenright}{\kern0pt}{\isacharparenright}{\kern0pt}{\isacharparenright}{\kern0pt}\ {\isacharparenleft}{\kern0pt}\isactrlbold n{\isasymlbrace}\isabound{P}{\isasymrbrace}{\isacharparenright}{\kern0pt}\ {\isacharparenleft}{\kern0pt}\isactrlbold n{\isasymlbrace}\isabound{c}{\isasymrbrace}{\isacharparenright}{\kern0pt}{\isacharparenright}{\kern0pt}\ {\isacharequal}{\kern0pt}\ \isaconst{prf{\isacharunderscore}{\kern0pt}derives{\isachardot}{\kern0pt}proves}\ {\isacharparenleft}{\kern0pt}\isaconst{sri{\isacharunderscore}{\kern0pt}host{\isachardot}{\kern0pt}sri{\isacharunderscore}{\kern0pt}derives}\ \isavar{E}\ \isavar{ar}\ \isavar{ante}\ {\isacharparenleft}{\kern0pt}\isaconst{sri{\isacharunderscore}{\kern0pt}tab{\isachardot}{\kern0pt}sgf{\isacharunderscore}{\kern0pt}gfix}\ \isavar{E}\ \isavar{ar}{\isacharparenright}{\kern0pt}\ {\isacharparenleft}{\kern0pt}{\isasymlambda}{\isacharunderscore}{\kern0pt}\ {\isacharunderscore}{\kern0pt}{\isachardot}{\kern0pt}\ {\isacharbrackleft}{\kern0pt}{\isacharbrackright}{\kern0pt}{\isacharparenright}{\kern0pt}{\isacharparenright}{\kern0pt}\ \isabound{P}\ {\isasymemptyset}\ \isabound{c}{\isacharparenright}{\kern0pt}}%
}%
\SNIP{SIGA-Paper-Statements:thm:hgt-goedel2-tab+1-0}{%
\isakeywordONE{thm}\isamarkupfalse%
\ hgt{\isacharunderscore}{\kern0pt}goedel{\isadigit{2}}{\isacharunderscore}{\kern0pt}tab%
\isanewline%
}%
\SNIP{SIGA-Paper-Statements:thm:hgt-goedel2-tab+1-1}{%
\isa{\isaconst{sri{\isacharunderscore}{\kern0pt}tab{\isacharunderscore}{\kern0pt}rev}\ \isavar{slt}\ \isavar{sR}\ \isavar{E}\ \isavar{ar}\ \isavar{lv}\ \isavar{ante}\ \isavar{arC}\ \isavar{anteC}\ {\isasymLongrightarrow}\ {\isasymexists}\isabound{Mi}\ \isabound{Ar}\ \isabound{Tm}{\isachardot}{\kern0pt}\ \isaconst{c{\isadigit{3}}x{\isacharunderscore}{\kern0pt}ix}\ \isavar{slt}\ \isavar{sR}\ \isavar{E}\ \isavar{ar}\ \isavar{lv}\ \isavar{ante}\ \isabound{Mi}\ \isabound{Ar}\ \isabound{Tm}\ {\isasymand}\ {\isasymnot}\ \isaconst{prf{\isacharunderscore}{\kern0pt}derives{\isachardot}{\kern0pt}entails}\ {\isacharparenleft}{\kern0pt}\isaconst{sri{\isacharunderscore}{\kern0pt}host{\isachardot}{\kern0pt}sri{\isacharunderscore}{\kern0pt}derives}\ \isavar{E}\ \isavar{ar}\ \isavar{ante}\ {\isacharparenleft}{\kern0pt}\isaconst{sri{\isacharunderscore}{\kern0pt}tab{\isachardot}{\kern0pt}sgf{\isacharunderscore}{\kern0pt}gfix}\ \isavar{E}\ \isavar{ar}{\isacharparenright}{\kern0pt}\ {\isacharparenleft}{\kern0pt}{\isasymlambda}{\isacharunderscore}{\kern0pt}\ {\isacharunderscore}{\kern0pt}{\isachardot}{\kern0pt}\ {\isacharbrackleft}{\kern0pt}{\isacharbrackright}{\kern0pt}{\isacharparenright}{\kern0pt}{\isacharparenright}{\kern0pt}\ {\isasymemptyset}\ {\isacharparenleft}{\kern0pt}\isactrlbold A\ \isactrlbold {\isasymcdot}\ {\isacharparenleft}{\kern0pt}\isactrlbold {\isasymlambda}{\isacharparenleft}{\kern0pt}\isactrlbold {\isasymnot}\isaconst{iChkD}\ {\isacharparenleft}{\kern0pt}\isaconst{drvChkIdxG}\ {\isacharparenleft}{\kern0pt}\isaconst{hostL}\ \isabound{Mi}\ \isabound{Ar}\ \isabound{Tm}\ {\isacharparenleft}{\kern0pt}\isaconst{hostLx}\ \isabound{Mi}\ {\isacharparenleft}{\kern0pt}\isaconst{chkGfixXIdx}\ {\isacharparenleft}{\kern0pt}\isaconst{miG}\ \isabound{Mi}{\isacharparenright}{\kern0pt}\ \isabound{Ar}\ {\isacharparenleft}{\kern0pt}\isaconst{wftXdIdx}\ {\isacharparenleft}{\kern0pt}\isaconst{miG}\ \isabound{Mi}{\isacharparenright}{\kern0pt}{\isacharparenright}{\kern0pt}{\isacharparenright}{\kern0pt}{\isacharparenright}{\kern0pt}{\isacharparenright}{\kern0pt}{\isacharparenright}{\kern0pt}\ \isactrlbold v\isactrlsub {\isadigit{0}}\ \isaconst{cEq{\isadigit{0}}{\isadigit{1}}}{\isacharparenright}{\kern0pt}{\isacharparenright}{\kern0pt}{\isacharparenright}{\kern0pt}\ {\isasymand}\ {\isacharparenleft}{\kern0pt}{\isasymforall}\isabound{P}\ \isabound{c}{\isachardot}{\kern0pt}\ {\isacharparenleft}{\kern0pt}{\isasymemptyset}\ {\isasymturnstile}\ \isaconst{iChkD}\ {\isacharparenleft}{\kern0pt}\isaconst{drvChkIdxG}\ {\isacharparenleft}{\kern0pt}\isaconst{hostL}\ \isabound{Mi}\ \isabound{Ar}\ \isabound{Tm}\ {\isacharparenleft}{\kern0pt}\isaconst{hostLx}\ \isabound{Mi}\ {\isacharparenleft}{\kern0pt}\isaconst{chkGfixXIdx}\ {\isacharparenleft}{\kern0pt}\isaconst{miG}\ \isabound{Mi}{\isacharparenright}{\kern0pt}\ \isabound{Ar}\ {\isacharparenleft}{\kern0pt}\isaconst{wftXdIdx}\ {\isacharparenleft}{\kern0pt}\isaconst{miG}\ \isabound{Mi}{\isacharparenright}{\kern0pt}{\isacharparenright}{\kern0pt}{\isacharparenright}{\kern0pt}{\isacharparenright}{\kern0pt}{\isacharparenright}{\kern0pt}{\isacharparenright}{\kern0pt}\ {\isacharparenleft}{\kern0pt}\isactrlbold n{\isasymlbrace}\isabound{P}{\isasymrbrace}{\isacharparenright}{\kern0pt}\ {\isacharparenleft}{\kern0pt}\isactrlbold n{\isasymlbrace}\isabound{c}{\isasymrbrace}{\isacharparenright}{\kern0pt}{\isacharparenright}{\kern0pt}\ {\isacharequal}{\kern0pt}\ \isaconst{prf{\isacharunderscore}{\kern0pt}derives{\isachardot}{\kern0pt}proves}\ {\isacharparenleft}{\kern0pt}\isaconst{sri{\isacharunderscore}{\kern0pt}host{\isachardot}{\kern0pt}sri{\isacharunderscore}{\kern0pt}derives}\ \isavar{E}\ \isavar{ar}\ \isavar{ante}\ {\isacharparenleft}{\kern0pt}\isaconst{sri{\isacharunderscore}{\kern0pt}tab{\isachardot}{\kern0pt}sgf{\isacharunderscore}{\kern0pt}gfix}\ \isavar{E}\ \isavar{ar}{\isacharparenright}{\kern0pt}\ {\isacharparenleft}{\kern0pt}{\isasymlambda}{\isacharunderscore}{\kern0pt}\ {\isacharunderscore}{\kern0pt}{\isachardot}{\kern0pt}\ {\isacharbrackleft}{\kern0pt}{\isacharbrackright}{\kern0pt}{\isacharparenright}{\kern0pt}{\isacharparenright}{\kern0pt}\ \isabound{P}\ {\isasymemptyset}\ \isabound{c}{\isacharparenright}{\kern0pt}}%
}%
\SNIP{SIGA-Paper-Statements:thm:bwe-emb-0}{%
\isakeywordONE{thm}\isamarkupfalse%
\ bwe{\isacharunderscore}{\kern0pt}emb%
\isanewline%
}%
\SNIP{SIGA-Paper-Statements:thm:bwe-emb-1}{%
\isa{\isaconst{inj}\ \isaconst{b{\isadigit{8}}{\isadigit{7}}w{\isacharunderscore}{\kern0pt}embw}\isasep\isanewline
}%
\SNIP{SIGA-Paper-Statements:thm:bwe-emb-2}{%
\isaconst{otq{\isacharunderscore}{\kern0pt}lt}\ {\isacharparenleft}{\kern0pt}\isaconst{b{\isadigit{8}}{\isadigit{7}}w{\isacharunderscore}{\kern0pt}embw}\ \isavar{x}{\isacharparenright}{\kern0pt}\ {\isacharparenleft}{\kern0pt}\isaconst{b{\isadigit{8}}{\isadigit{7}}w{\isacharunderscore}{\kern0pt}embw}\ \isavar{y}{\isacharparenright}{\kern0pt}\ {\isacharequal}{\kern0pt}\ \isaconst{otw{\isacharunderscore}{\kern0pt}lt}\ \isavar{x}\ \isavar{y}\isasep\isanewline
}%
\SNIP{SIGA-Paper-Statements:thm:bwe-emb-3}{%
{\isasymlbrakk}\isaconst{otw{\isacharunderscore}{\kern0pt}valid}\ \isavar{x}{\isacharsemicolon}{\kern0pt}\ \isaconst{b{\isadigit{8}}{\isadigit{7}}w{\isacharunderscore}{\kern0pt}top{\isadigit{0}}}\ \isavar{x}{\isasymrbrakk}\ {\isasymLongrightarrow}\ \isaconst{otq{\isacharunderscore}{\kern0pt}lev}\ {\isacharparenleft}{\kern0pt}\isaconst{b{\isadigit{8}}{\isadigit{7}}w{\isacharunderscore}{\kern0pt}embw}\ \isavar{x}{\isacharparenright}{\kern0pt}}%
}%
\SNIP{SIGA-Paper-Statements:thm:bwe-c-def-0}{%
\isakeywordONE{thm}\isamarkupfalse%
\ bwe{\isacharunderscore}{\kern0pt}c{\isacharunderscore}{\kern0pt}def%
\isanewline%
}%
\SNIP{SIGA-Paper-Statements:thm:bwe-c-def-1}{%
\isa{\isaconst{bwe{\isacharunderscore}{\kern0pt}c}\ \isavar{x}\ {\isacharequal}{\kern0pt}\ \isaconst{otq{\isacharunderscore}{\kern0pt}code}\ {\isacharparenleft}{\kern0pt}\isaconst{b{\isadigit{8}}{\isadigit{7}}w{\isacharunderscore}{\kern0pt}embw}\ \isavar{x}{\isacharparenright}{\kern0pt}}%
}%
\SNIP{SIGA-Paper-Statements:thm:bwe-down-0}{%
\isakeywordONE{thm}\isamarkupfalse%
\ bwe{\isacharunderscore}{\kern0pt}down%
\isanewline%
}%
\SNIP{SIGA-Paper-Statements:thm:bwe-down-1}{%
\isa{{\isasymlbrakk}\isaconst{otq{\isacharunderscore}{\kern0pt}lev}\ \isavar{t}{\isacharsemicolon}{\kern0pt}\ \isaconst{otw{\isacharunderscore}{\kern0pt}valid}\ \isavar{x}{\isacharsemicolon}{\kern0pt}\ \isaconst{b{\isadigit{8}}{\isadigit{7}}w{\isacharunderscore}{\kern0pt}top{\isadigit{0}}}\ \isavar{x}{\isacharsemicolon}{\kern0pt}\ \isaconst{otq{\isacharunderscore}{\kern0pt}lt}\ \isavar{t}\ {\isacharparenleft}{\kern0pt}\isaconst{b{\isadigit{8}}{\isadigit{7}}w{\isacharunderscore}{\kern0pt}embw}\ \isavar{x}{\isacharparenright}{\kern0pt}{\isasymrbrakk}\ {\isasymLongrightarrow}\ {\isasymexists}\isabound{y}{\isachardot}{\kern0pt}\ \isaconst{otw{\isacharunderscore}{\kern0pt}valid}\ \isabound{y}\ {\isasymand}\ \isaconst{b{\isadigit{8}}{\isadigit{7}}w{\isacharunderscore}{\kern0pt}top{\isadigit{0}}}\ \isabound{y}\ {\isasymand}\ \isavar{t}\ {\isacharequal}{\kern0pt}\ \isaconst{b{\isadigit{8}}{\isadigit{7}}w{\isacharunderscore}{\kern0pt}embw}\ \isabound{y}}%
}%
\SNIP{SIGA-Paper-Statements:thm:bwe-top0-seg-0}{%
\isakeywordONE{thm}\isamarkupfalse%
\ bwe{\isacharunderscore}{\kern0pt}top{\isadigit{0}}{\isacharunderscore}{\kern0pt}seg%
\isanewline%
}%
\SNIP{SIGA-Paper-Statements:thm:bwe-top0-seg-1}{%
\isa{\isaconst{otw{\isacharunderscore}{\kern0pt}valid}\ \isavar{x}\ {\isasymLongrightarrow}\ \isaconst{b{\isadigit{8}}{\isadigit{7}}w{\isacharunderscore}{\kern0pt}top{\isadigit{0}}}\ \isavar{x}\ {\isacharequal}{\kern0pt}\ \isaconst{otw{\isacharunderscore}{\kern0pt}lt}\ \isavar{x}\ {\isacharparenleft}{\kern0pt}\isaconst{WP}\ {\isacharparenleft}{\kern0pt}\isaconst{Some}\ {\isadigit{1}}{\isacharparenright}{\kern0pt}\ \isaconst{WZ}\ \isaconst{WZ}{\isacharparenright}{\kern0pt}}%
}%
\SNIP{SIGA-Paper-Statements:context:rga+82-0}{%
\isakeywordONE{context}\isamarkupfalse%
\ rga%
}%
\SNIP{SIGA-Paper-Statements:thm:bwe-code-emb-0}{%
\isakeywordONE{thm}\isamarkupfalse%
\ bwe{\isacharunderscore}{\kern0pt}code{\isacharunderscore}{\kern0pt}emb%
\isanewline%
}%
\SNIP{SIGA-Paper-Statements:thm:bwe-code-emb-1}{%
\isa{{\isasymlbrakk}\isaconst{otw{\isacharunderscore}{\kern0pt}valid}\ \isavar{x}{\isacharsemicolon}{\kern0pt}\ \isaconst{b{\isadigit{8}}{\isadigit{7}}w{\isacharunderscore}{\kern0pt}top{\isadigit{0}}}\ \isavar{x}{\isacharsemicolon}{\kern0pt}\ \isaconst{otw{\isacharunderscore}{\kern0pt}valid}\ \isavar{y}{\isacharsemicolon}{\kern0pt}\ \isaconst{b{\isadigit{8}}{\isadigit{7}}w{\isacharunderscore}{\kern0pt}top{\isadigit{0}}}\ \isavar{y}{\isasymrbrakk}\ {\isasymLongrightarrow}\ \isaconst{pr{\isadigit{2}}fi}\ \isaconst{otqVIdx}\ {\isadigit{0}}\ {\isacharparenleft}{\kern0pt}\isaconst{bwe{\isacharunderscore}{\kern0pt}c}\ \isavar{x}{\isacharparenright}{\kern0pt}\ {\isasymnoteq}\ {\isadigit{0}}\isasep\isanewline
}%
\SNIP{SIGA-Paper-Statements:thm:bwe-code-emb-2}{%
{\isasymlbrakk}\isaconst{otw{\isacharunderscore}{\kern0pt}valid}\ \isavar{x}{\isacharsemicolon}{\kern0pt}\ \isaconst{b{\isadigit{8}}{\isadigit{7}}w{\isacharunderscore}{\kern0pt}top{\isadigit{0}}}\ \isavar{x}{\isacharsemicolon}{\kern0pt}\ \isaconst{otw{\isacharunderscore}{\kern0pt}valid}\ \isavar{y}{\isacharsemicolon}{\kern0pt}\ \isaconst{b{\isadigit{8}}{\isadigit{7}}w{\isacharunderscore}{\kern0pt}top{\isadigit{0}}}\ \isavar{y}{\isasymrbrakk}\ {\isasymLongrightarrow}\ \isaconst{pk{\isacharunderscore}{\kern0pt}lt}\ {\isacharparenleft}{\kern0pt}\isaconst{pjLtIdx}\ \isaconst{otqVIdx}\ \isaconst{otq{\isadigit{3}}Idx}{\isacharparenright}{\kern0pt}\ {\isacharparenleft}{\kern0pt}\isaconst{bwe{\isacharunderscore}{\kern0pt}c}\ \isavar{x}{\isacharparenright}{\kern0pt}\ {\isacharparenleft}{\kern0pt}\isaconst{bwe{\isacharunderscore}{\kern0pt}c}\ \isavar{y}{\isacharparenright}{\kern0pt}\ {\isacharequal}{\kern0pt}\ \isaconst{otw{\isacharunderscore}{\kern0pt}lt}\ \isavar{x}\ \isavar{y}\isasep\isanewline
}%
\SNIP{SIGA-Paper-Statements:thm:bwe-code-emb-3}{%
{\isasymlbrakk}\isaconst{otw{\isacharunderscore}{\kern0pt}valid}\ \isavar{x}{\isacharsemicolon}{\kern0pt}\ \isaconst{b{\isadigit{8}}{\isadigit{7}}w{\isacharunderscore}{\kern0pt}top{\isadigit{0}}}\ \isavar{x}{\isacharsemicolon}{\kern0pt}\ \isaconst{otw{\isacharunderscore}{\kern0pt}valid}\ \isavar{y}{\isacharsemicolon}{\kern0pt}\ \isaconst{b{\isadigit{8}}{\isadigit{7}}w{\isacharunderscore}{\kern0pt}top{\isadigit{0}}}\ \isavar{y}{\isasymrbrakk}\ {\isasymLongrightarrow}\ {\isacharparenleft}{\kern0pt}\isaconst{bwe{\isacharunderscore}{\kern0pt}c}\ \isavar{x}\ {\isacharequal}{\kern0pt}\ \isaconst{bwe{\isacharunderscore}{\kern0pt}c}\ \isavar{y}{\isacharparenright}{\kern0pt}\ {\isacharequal}{\kern0pt}\ {\isacharparenleft}{\kern0pt}\isavar{x}\ {\isacharequal}{\kern0pt}\ \isavar{y}{\isacharparenright}{\kern0pt}}%
}%
\SNIP{SIGA-Paper-Statements:thm:bwe-fld-rd-0}{%
\isakeywordONE{thm}\isamarkupfalse%
\ bwe{\isacharunderscore}{\kern0pt}fld{\isacharunderscore}{\kern0pt}rd%
\isanewline%
}%
\SNIP{SIGA-Paper-Statements:thm:bwe-fld-rd-1}{%
\isa{{\isasymlbrakk}\isaconst{pr{\isadigit{2}}fi}\ \isaconst{otqVIdx}\ {\isadigit{0}}\ \isavar{a}\ {\isasymnoteq}\ {\isadigit{0}}{\isacharsemicolon}{\kern0pt}\ \isaconst{pr{\isadigit{2}}fi}\ \isaconst{otqVIdx}\ {\isadigit{0}}\ \isavar{b}\ {\isasymnoteq}\ {\isadigit{0}}{\isasymrbrakk}\ {\isasymLongrightarrow}\ \isaconst{pk{\isacharunderscore}{\kern0pt}lt}\ {\isacharparenleft}{\kern0pt}\isaconst{pjLtIdx}\ \isaconst{otqVIdx}\ \isaconst{otq{\isadigit{3}}Idx}{\isacharparenright}{\kern0pt}\ \isavar{a}\ \isavar{b}\ {\isacharequal}{\kern0pt}\ \isaconst{otq{\isacharunderscore}{\kern0pt}lt}\ {\isacharparenleft}{\kern0pt}\isaconst{otq{\isacharunderscore}{\kern0pt}dec}\ \isavar{a}{\isacharparenright}{\kern0pt}\ {\isacharparenleft}{\kern0pt}\isaconst{otq{\isacharunderscore}{\kern0pt}dec}\ \isavar{b}{\isacharparenright}{\kern0pt}}%
}%
\SNIP{SIGA-Paper-Statements:thm:bwe-out-0}{%
\isakeywordONE{thm}\isamarkupfalse%
\ bwe{\isacharunderscore}{\kern0pt}out%
\isanewline%
}%
\SNIP{SIGA-Paper-Statements:thm:bwe-out-1}{%
\isa{\isaconst{pr{\isadigit{2}}fi}\ \isaconst{otqVIdx}\ {\isadigit{0}}\ \isavar{a}\ {\isacharequal}{\kern0pt}\ {\isadigit{0}}\ {\isasymLongrightarrow}\ \isaconst{pk{\isacharunderscore}{\kern0pt}lt}\ {\isacharparenleft}{\kern0pt}\isaconst{pjLtIdx}\ \isaconst{otqVIdx}\ \isaconst{otq{\isadigit{3}}Idx}{\isacharparenright}{\kern0pt}\ \isavar{a}\ \isavar{b}\ {\isacharequal}{\kern0pt}\ \isaconst{pk{\isacharunderscore}{\kern0pt}lt}\ {\isacharparenleft}{\kern0pt}\isaconst{pjLtIdx}\ \isaconst{otqVIdx}\ \isaconst{otq{\isadigit{3}}Idx}{\isacharparenright}{\kern0pt}\ {\isadigit{0}}\ \isavar{b}\ {\isasymand}\ \isaconst{pk{\isacharunderscore}{\kern0pt}lt}\ {\isacharparenleft}{\kern0pt}\isaconst{pjLtIdx}\ \isaconst{otqVIdx}\ \isaconst{otq{\isadigit{3}}Idx}{\isacharparenright}{\kern0pt}\ \isavar{b}\ \isavar{a}\ {\isacharequal}{\kern0pt}\ \isaconst{pk{\isacharunderscore}{\kern0pt}lt}\ {\isacharparenleft}{\kern0pt}\isaconst{pjLtIdx}\ \isaconst{otqVIdx}\ \isaconst{otq{\isadigit{3}}Idx}{\isacharparenright}{\kern0pt}\ \isavar{b}\ {\isadigit{0}}}%
}%
\SNIP{SIGA-Paper-Statements:thm:bwe-not-below0-0}{%
\isakeywordONE{thm}\isamarkupfalse%
\ bwe{\isacharunderscore}{\kern0pt}not{\isacharunderscore}{\kern0pt}below{\isadigit{0}}%
\isanewline%
}%
\SNIP{SIGA-Paper-Statements:thm:bwe-not-below0-1}{%
\isa{{\isasymnot}\ \isaconst{pk{\isacharunderscore}{\kern0pt}lt}\ {\isacharparenleft}{\kern0pt}\isaconst{pjLtIdx}\ \isaconst{otqVIdx}\ \isaconst{otq{\isadigit{3}}Idx}{\isacharparenright}{\kern0pt}\ \isavar{b}\ {\isadigit{0}}}%
}%
\SNIP{SIGA-Paper-Statements:thm:bwe-fld-iso-0}{%
\isakeywordONE{thm}\isamarkupfalse%
\ bwe{\isacharunderscore}{\kern0pt}fld{\isacharunderscore}{\kern0pt}iso%
\isanewline%
}%
\SNIP{SIGA-Paper-Statements:thm:bwe-fld-iso-1}{%
\isa{\isaconst{bij{\isacharunderscore}{\kern0pt}betw}\ \isaconst{otq{\isacharunderscore}{\kern0pt}dec}\ {\isacharbraceleft}{\kern0pt}\isabound{a}{\isachardot}{\kern0pt}\ \isaconst{pr{\isadigit{2}}fi}\ \isaconst{otqVIdx}\ {\isadigit{0}}\ \isabound{a}\ {\isasymnoteq}\ {\isadigit{0}}{\isacharbraceright}{\kern0pt}\ {\isacharbraceleft}{\kern0pt}\isabound{t}{\isachardot}{\kern0pt}\ \isaconst{otq{\isacharunderscore}{\kern0pt}lev}\ \isabound{t}{\isacharbraceright}{\kern0pt}}%
}%
\SNIP{SIGA-Paper-Statements:context:sri-tab+11-0}{%
\isakeywordONE{context}\isamarkupfalse%
\ sri{\isacharunderscore}{\kern0pt}tab%
}%
\SNIP{SIGA-Paper-Statements:thm:sgfR-pos-ri-0}{%
\isakeywordONE{thm}\isamarkupfalse%
\ sgfR{\isacharunderscore}{\kern0pt}pos{\isacharunderscore}{\kern0pt}ri%
\isanewline%
}%
\SNIP{SIGA-Paper-Statements:thm:sgfR-pos-ri-1}{%
\isa{{\isasymlbrakk}\isavar{k{\isadigit{0}}{\isachardot}{\kern0pt}{\isadigit{0}}}\ {\isasymin}\ \isafree{E}{\isacharsemicolon}{\kern0pt}\ \isaconst{length}\ \isavar{ts}\ {\isacharequal}{\kern0pt}\ \isafree{ar}\ \isavar{k{\isadigit{0}}{\isachardot}{\kern0pt}{\isadigit{0}}}{\isacharsemicolon}{\kern0pt}\ \isaconst{sgfR{\isacharunderscore}{\kern0pt}pos}\ \isavar{k}\ \isavar{b}{\isasymrbrakk}\ {\isasymLongrightarrow}\ \isaconst{sgfR{\isacharunderscore}{\kern0pt}pos}\ \isavar{k}\ {\isacharparenleft}{\kern0pt}\isaconst{sri{\isacharunderscore}{\kern0pt}F}\ \isavar{k{\isadigit{0}}{\isachardot}{\kern0pt}{\isadigit{0}}}\ \isavar{ts}\ \isavar{b}{\isacharparenright}{\kern0pt}}%
}%
\SNIP{SIGA-Paper-Statements:context:rga+83-0}{%
\isakeywordONE{context}\isamarkupfalse%
\ rga%
}%
\SNIP{SIGA-Paper-Statements:thm:sgfr-Phi-def-0}{%
\isakeywordONE{thm}\isamarkupfalse%
\ sgfr{\isacharunderscore}{\kern0pt}Phi{\isacharunderscore}{\kern0pt}def%
\isanewline%
}%
\SNIP{SIGA-Paper-Statements:thm:sgfr-Phi-def-1}{%
\isa{\isaconst{sgfr{\isacharunderscore}{\kern0pt}Phi}\ {\isasymequiv}\ \isactrlbold v\isactrlsub {\isadigit{0}}\ \isactrlbold {\isacharequal}{\kern0pt}\ \isactrlbold {\isadigit{0}}\ \isactrlbold {\isasymand}\ \isaconst{sri{\isacharunderscore}{\kern0pt}tab{\isachardot}{\kern0pt}sri{\isacharunderscore}{\kern0pt}F}\ {\isadigit{1}}{\isadigit{0}}\ {\isacharbrackleft}{\kern0pt}\isaconst{trmVar}\ {\isadigit{1}}\ \isactrlbold {\isasymcdot}\ {\isacharparenleft}{\kern0pt}\isactrlbold n{\isadigit{1}}{\isacharparenright}{\kern0pt}{\isacharbrackright}{\kern0pt}\ {\isacharparenleft}{\kern0pt}\isactrlbold {\isadigit{0}}\ \isactrlbold {\isacharequal}{\kern0pt}\ \isactrlbold n{\isadigit{1}}{\isacharparenright}{\kern0pt}}%
}%
\SNIP{SIGA-Paper-Statements:thm:sgfr-c-def-0}{%
\isakeywordONE{thm}\isamarkupfalse%
\ sgfr{\isacharunderscore}{\kern0pt}c{\isacharunderscore}{\kern0pt}def%
\isanewline%
}%
\SNIP{SIGA-Paper-Statements:thm:sgfr-c-def-1}{%
\isa{\isaconst{sgfr{\isacharunderscore}{\kern0pt}c}\ {\isasymequiv}\ \isactrlbold v\isactrlsub {\isadigit{0}}\ \isactrlbold {\isacharequal}{\kern0pt}\ \isactrlbold n{\isadigit{1}}}%
}%
\SNIP{SIGA-Paper-Statements:thm:sgfr-pos-relaxed-0}{%
\isakeywordONE{thm}\isamarkupfalse%
\ sgfr{\isacharunderscore}{\kern0pt}pos{\isacharunderscore}{\kern0pt}relaxed%
\isanewline%
}%
\SNIP{SIGA-Paper-Statements:thm:sgfr-pos-relaxed-1}{%
\isa{\isaconst{sri{\isacharunderscore}{\kern0pt}tab{\isachardot}{\kern0pt}sgfR{\isacharunderscore}{\kern0pt}pos}\ {\isacharbraceleft}{\kern0pt}{\isadigit{1}}{\isadigit{0}}{\isacharbraceright}{\kern0pt}\ {\isacharparenleft}{\kern0pt}{\isasymlambda}{\isacharunderscore}{\kern0pt}{\isachardot}{\kern0pt}\ {\isadigit{1}}{\isacharparenright}{\kern0pt}\ {\isadigit{1}}\ \isaconst{sgfr{\isacharunderscore}{\kern0pt}Phi}}%
}%
\SNIP{SIGA-Paper-Statements:thm:sgfr-not-pos-landed-0}{%
\isakeywordONE{thm}\isamarkupfalse%
\ sgfr{\isacharunderscore}{\kern0pt}not{\isacharunderscore}{\kern0pt}pos{\isacharunderscore}{\kern0pt}landed%
\isanewline%
}%
\SNIP{SIGA-Paper-Statements:thm:sgfr-not-pos-landed-1}{%
\isa{{\isasymnot}\ \isaconst{sri{\isacharunderscore}{\kern0pt}tab{\isachardot}{\kern0pt}sgf{\isacharunderscore}{\kern0pt}pos}\ {\isacharbraceleft}{\kern0pt}{\isadigit{1}}{\isadigit{0}}{\isacharbraceright}{\kern0pt}\ {\isacharparenleft}{\kern0pt}{\isasymlambda}{\isacharunderscore}{\kern0pt}{\isachardot}{\kern0pt}\ {\isadigit{1}}{\isacharparenright}{\kern0pt}\ {\isadigit{1}}\ \isaconst{sgfr{\isacharunderscore}{\kern0pt}Phi}}%
}%
\SNIP{SIGA-Paper-Statements:thm:sgfr-contra-0}{%
\isakeywordONE{thm}\isamarkupfalse%
\ sgfr{\isacharunderscore}{\kern0pt}contra%
\isanewline%
}%
\SNIP{SIGA-Paper-Statements:thm:sgfr-contra-1}{%
\isa{\isaconst{prf{\isacharunderscore}{\kern0pt}derives{\isachardot}{\kern0pt}entails}\ {\isacharparenleft}{\kern0pt}\isaconst{sri{\isacharunderscore}{\kern0pt}host{\isachardot}{\kern0pt}sri{\isacharunderscore}{\kern0pt}derives}\ {\isacharbraceleft}{\kern0pt}{\isadigit{1}}{\isadigit{0}}{\isacharbraceright}{\kern0pt}\ {\isacharparenleft}{\kern0pt}{\isasymlambda}{\isacharunderscore}{\kern0pt}{\isachardot}{\kern0pt}\ {\isadigit{1}}{\isacharparenright}{\kern0pt}\ \isaconst{scs{\isacharunderscore}{\kern0pt}ante}\ {\isacharparenleft}{\kern0pt}\isaconst{sri{\isacharunderscore}{\kern0pt}tab{\isachardot}{\kern0pt}sgfR{\isacharunderscore}{\kern0pt}gfix}\ {\isacharbraceleft}{\kern0pt}{\isadigit{1}}{\isadigit{0}}{\isacharbraceright}{\kern0pt}\ {\isacharparenleft}{\kern0pt}{\isasymlambda}{\isacharunderscore}{\kern0pt}{\isachardot}{\kern0pt}\ {\isadigit{1}}{\isacharparenright}{\kern0pt}{\isacharparenright}{\kern0pt}\ {\isacharparenleft}{\kern0pt}{\isasymlambda}{\isacharunderscore}{\kern0pt}\ {\isacharunderscore}{\kern0pt}{\isachardot}{\kern0pt}\ {\isacharbrackleft}{\kern0pt}{\isacharbrackright}{\kern0pt}{\isacharparenright}{\kern0pt}{\isacharparenright}{\kern0pt}\ {\isasymemptyset}\ {\isacharparenleft}{\kern0pt}\isactrlbold {\isadigit{0}}\ \isactrlbold {\isacharequal}{\kern0pt}\ \isactrlbold n{\isadigit{1}}{\isacharparenright}{\kern0pt}}%
}%
\SNIP{SIGA-Paper-Statements:thm:sgfr-contra-both-0}{%
\isakeywordONE{thm}\isamarkupfalse%
\ sgfr{\isacharunderscore}{\kern0pt}contra{\isacharunderscore}{\kern0pt}both%
\isanewline%
}%
\SNIP{SIGA-Paper-Statements:thm:sgfr-contra-both-1}{%
\isa{\isaconst{prf{\isacharunderscore}{\kern0pt}derives{\isachardot}{\kern0pt}entails}\ {\isacharparenleft}{\kern0pt}\isaconst{sri{\isacharunderscore}{\kern0pt}host{\isachardot}{\kern0pt}sri{\isacharunderscore}{\kern0pt}derives}\ {\isacharbraceleft}{\kern0pt}{\isadigit{1}}{\isadigit{0}}{\isacharbraceright}{\kern0pt}\ {\isacharparenleft}{\kern0pt}{\isasymlambda}{\isacharunderscore}{\kern0pt}{\isachardot}{\kern0pt}\ {\isadigit{1}}{\isacharparenright}{\kern0pt}\ \isaconst{scs{\isacharunderscore}{\kern0pt}ante}\ {\isacharparenleft}{\kern0pt}\isaconst{sri{\isacharunderscore}{\kern0pt}tab{\isachardot}{\kern0pt}sgfR{\isacharunderscore}{\kern0pt}both}\ {\isacharbraceleft}{\kern0pt}{\isadigit{1}}{\isadigit{0}}{\isacharbraceright}{\kern0pt}\ {\isacharparenleft}{\kern0pt}{\isasymlambda}{\isacharunderscore}{\kern0pt}{\isachardot}{\kern0pt}\ {\isadigit{1}}{\isacharparenright}{\kern0pt}{\isacharparenright}{\kern0pt}\ {\isacharparenleft}{\kern0pt}{\isasymlambda}{\isacharunderscore}{\kern0pt}\ {\isacharunderscore}{\kern0pt}{\isachardot}{\kern0pt}\ {\isacharbrackleft}{\kern0pt}{\isacharbrackright}{\kern0pt}{\isacharparenright}{\kern0pt}{\isacharparenright}{\kern0pt}\ {\isasymemptyset}\ {\isacharparenleft}{\kern0pt}\isactrlbold {\isadigit{0}}\ \isactrlbold {\isacharequal}{\kern0pt}\ \isactrlbold n{\isadigit{1}}{\isacharparenright}{\kern0pt}}%
}%
\SNIP{SIGA-Paper-Statements:thm:sgfr-landed-consistent-0}{%
\isakeywordONE{thm}\isamarkupfalse%
\ sgfr{\isacharunderscore}{\kern0pt}landed{\isacharunderscore}{\kern0pt}consistent%
\isanewline%
}%
\SNIP{SIGA-Paper-Statements:thm:sgfr-landed-consistent-1}{%
\isa{{\isasymnot}\ \isaconst{prf{\isacharunderscore}{\kern0pt}derives{\isachardot}{\kern0pt}entails}\ {\isacharparenleft}{\kern0pt}\isaconst{sri{\isacharunderscore}{\kern0pt}host{\isachardot}{\kern0pt}sri{\isacharunderscore}{\kern0pt}derives}\ {\isacharbraceleft}{\kern0pt}{\isadigit{1}}{\isadigit{0}}{\isacharbraceright}{\kern0pt}\ {\isacharparenleft}{\kern0pt}{\isasymlambda}{\isacharunderscore}{\kern0pt}{\isachardot}{\kern0pt}\ {\isadigit{1}}{\isacharparenright}{\kern0pt}\ \isaconst{scs{\isacharunderscore}{\kern0pt}ante}\ {\isacharparenleft}{\kern0pt}\isaconst{sri{\isacharunderscore}{\kern0pt}tab{\isachardot}{\kern0pt}sgf{\isacharunderscore}{\kern0pt}gfix}\ {\isacharbraceleft}{\kern0pt}{\isadigit{1}}{\isadigit{0}}{\isacharbraceright}{\kern0pt}\ {\isacharparenleft}{\kern0pt}{\isasymlambda}{\isacharunderscore}{\kern0pt}{\isachardot}{\kern0pt}\ {\isadigit{1}}{\isacharparenright}{\kern0pt}{\isacharparenright}{\kern0pt}\ {\isacharparenleft}{\kern0pt}{\isasymlambda}{\isacharunderscore}{\kern0pt}\ {\isacharunderscore}{\kern0pt}{\isachardot}{\kern0pt}\ {\isacharbrackleft}{\kern0pt}{\isacharbrackright}{\kern0pt}{\isacharparenright}{\kern0pt}{\isacharparenright}{\kern0pt}\ {\isasymemptyset}\ {\isacharparenleft}{\kern0pt}\isactrlbold {\isadigit{0}}\ \isactrlbold {\isacharequal}{\kern0pt}\ \isactrlbold n{\isadigit{1}}{\isacharparenright}{\kern0pt}}%
}%
\SNIP{SIGA-Paper-Statements:context:sri-host0+7-0}{%
\isakeywordONE{context}\isamarkupfalse%
\ sri{\isacharunderscore}{\kern0pt}host{\isadigit{0}}%
}%
\SNIP{SIGA-Paper-Statements:thm:sgfr-contra-gen-0}{%
\isakeywordONE{thm}\isamarkupfalse%
\ sgfr{\isacharunderscore}{\kern0pt}contra{\isacharunderscore}{\kern0pt}gen%
\isanewline%
}%
\SNIP{SIGA-Paper-Statements:thm:sgfr-contra-gen-1}{%
\isa{{\isasymlbrakk}{\isasymAnd}\isabound{P}\ \isabound{{\isasymGamma}}\ \isabound{c}{\isachardot}{\kern0pt}\ \isaconst{sgfR{\isacharunderscore}{\kern0pt}gfix}\ \isabound{P}\ \isabound{{\isasymGamma}}\ \isabound{c}\ {\isasymLongrightarrow}\ \isafree{X}\ \isabound{P}\ \isabound{{\isasymGamma}}\ \isabound{c}{\isacharsemicolon}{\kern0pt}\ {\isadigit{1}}{\isadigit{0}}\ {\isasymin}\ \isafree{E}{\isacharsemicolon}{\kern0pt}\ \isafree{ar}\ {\isadigit{1}}{\isadigit{0}}\ {\isacharequal}{\kern0pt}\ {\isadigit{1}}{\isacharsemicolon}{\kern0pt}\ {\isasymAnd}\isabound{t}{\isachardot}{\kern0pt}\ \isafree{ante}\ {\isadigit{1}}{\isadigit{0}}\ {\isacharbrackleft}{\kern0pt}\isabound{t}{\isacharbrackright}{\kern0pt}\ {\isacharequal}{\kern0pt}\ \isabound{t}{\isasymrbrakk}\ {\isasymLongrightarrow}\ {\isasymemptyset}\ {\isasymturnstile}\ \isactrlbold {\isadigit{0}}\ \isactrlbold {\isacharequal}{\kern0pt}\ \isactrlbold n{\isadigit{1}}}%
}%
\SNIP{SIGA-Paper-Statements:thm:sgfr-N-of-neg-0}{%
\isakeywordONE{thm}\isamarkupfalse%
\ sgfr{\isacharunderscore}{\kern0pt}N{\isacharunderscore}{\kern0pt}of{\isacharunderscore}{\kern0pt}neg%
\isanewline%
}%
\SNIP{SIGA-Paper-Statements:thm:sgfr-N-of-neg-1}{%
\isa{\isavar{{\isasymGamma}}\ {\isasymturnstile}\ \isactrlbold {\isasymnot}\isavar{a}\ {\isasymLongrightarrow}\ \isavar{{\isasymGamma}}\ {\isasymturnstile}\ \isavar{a}\ \isactrlbold N}%
}%
\SNIP{SIGA-Paper-Statements:context:sri-tab+12-0}{%
\isakeywordONE{context}\isamarkupfalse%
\ sri{\isacharunderscore}{\kern0pt}tab%
}%
\SNIP{SIGA-Paper-Statements:thm:sgfR-of-sgf-0}{%
\isakeywordONE{thm}\isamarkupfalse%
\ sgfR{\isacharunderscore}{\kern0pt}of{\isacharunderscore}{\kern0pt}sgf%
\isanewline%
}%
\SNIP{SIGA-Paper-Statements:thm:sgfR-of-sgf-1}{%
\isa{\isaconst{sgf{\isacharunderscore}{\kern0pt}pos}\ \isavar{k}\ \isavar{t}\ {\isasymLongrightarrow}\ \isaconst{sgfR{\isacharunderscore}{\kern0pt}pos}\ \isavar{k}\ \isavar{t}\isasep\isanewline
}%
\SNIP{SIGA-Paper-Statements:thm:sgfR-of-sgf-2}{%
\isaconst{sgf{\isacharunderscore}{\kern0pt}neg}\ \isavar{k}\ \isavar{t}\ {\isasymLongrightarrow}\ \isaconst{sgfR{\isacharunderscore}{\kern0pt}neg}\ \isavar{k}\ \isavar{t}}%
}%
\SNIP{SIGA-Paper-Statements:thm:sgfR-of-gfix-0}{%
\isakeywordONE{thm}\isamarkupfalse%
\ sgfR{\isacharunderscore}{\kern0pt}of{\isacharunderscore}{\kern0pt}gfix%
\isanewline%
}%
\SNIP{SIGA-Paper-Statements:thm:sgfR-of-gfix-1}{%
\isa{\isaconst{sgf{\isacharunderscore}{\kern0pt}gfix}\ \isavar{P}\ \isavar{{\isasymGamma}}\ \isavar{c}\ {\isasymLongrightarrow}\ \isaconst{sgfR{\isacharunderscore}{\kern0pt}gfix}\ \isavar{P}\ \isavar{{\isasymGamma}}\ \isavar{c}}%
}%
\SNIP{SIGA-Paper-Statements:context:rga+84-0}{%
\isakeywordONE{context}\isamarkupfalse%
\ rga%
}%
\SNIP{SIGA-Paper-Statements:thm:sgfr-host-0}{%
\isakeywordONE{thm}\isamarkupfalse%
\ sgfr{\isacharunderscore}{\kern0pt}host%
\isanewline%
}%
\SNIP{SIGA-Paper-Statements:thm:sgfr-host-1}{%
\isa{\isaconst{sri{\isacharunderscore}{\kern0pt}host}\ \isaconst{sri{\isacharunderscore}{\kern0pt}nlt}\ \isaconst{sri{\isacharunderscore}{\kern0pt}nR}\ {\isacharbraceleft}{\kern0pt}{\isadigit{1}}{\isadigit{0}}{\isacharbraceright}{\kern0pt}\ {\isacharparenleft}{\kern0pt}{\isasymlambda}{\isacharunderscore}{\kern0pt}{\isachardot}{\kern0pt}\ {\isadigit{1}}{\isacharparenright}{\kern0pt}\ {\isacharparenleft}{\kern0pt}{\isasymlambda}{\isacharunderscore}{\kern0pt}{\isachardot}{\kern0pt}\ {\isadigit{0}}{\isacharparenright}{\kern0pt}\ \isaconst{scs{\isacharunderscore}{\kern0pt}ante}\ {\isacharparenleft}{\kern0pt}\isaconst{sri{\isacharunderscore}{\kern0pt}tab{\isachardot}{\kern0pt}sgfR{\isacharunderscore}{\kern0pt}gfix}\ {\isacharbraceleft}{\kern0pt}{\isadigit{1}}{\isadigit{0}}{\isacharbraceright}{\kern0pt}\ {\isacharparenleft}{\kern0pt}{\isasymlambda}{\isacharunderscore}{\kern0pt}{\isachardot}{\kern0pt}\ {\isadigit{1}}{\isacharparenright}{\kern0pt}{\isacharparenright}{\kern0pt}}%
}%
\SNIP{SIGA-Paper-Statements:thm:sgfr-host-both-0}{%
\isakeywordONE{thm}\isamarkupfalse%
\ sgfr{\isacharunderscore}{\kern0pt}host{\isacharunderscore}{\kern0pt}both%
\isanewline%
}%
\SNIP{SIGA-Paper-Statements:thm:sgfr-host-both-1}{%
\isa{\isaconst{sri{\isacharunderscore}{\kern0pt}host}\ \isaconst{sri{\isacharunderscore}{\kern0pt}nlt}\ \isaconst{sri{\isacharunderscore}{\kern0pt}nR}\ {\isacharbraceleft}{\kern0pt}{\isadigit{1}}{\isadigit{0}}{\isacharbraceright}{\kern0pt}\ {\isacharparenleft}{\kern0pt}{\isasymlambda}{\isacharunderscore}{\kern0pt}{\isachardot}{\kern0pt}\ {\isadigit{1}}{\isacharparenright}{\kern0pt}\ {\isacharparenleft}{\kern0pt}{\isasymlambda}{\isacharunderscore}{\kern0pt}{\isachardot}{\kern0pt}\ {\isadigit{0}}{\isacharparenright}{\kern0pt}\ \isaconst{scs{\isacharunderscore}{\kern0pt}ante}\ {\isacharparenleft}{\kern0pt}\isaconst{sri{\isacharunderscore}{\kern0pt}tab{\isachardot}{\kern0pt}sgfR{\isacharunderscore}{\kern0pt}both}\ {\isacharbraceleft}{\kern0pt}{\isadigit{1}}{\isadigit{0}}{\isacharbraceright}{\kern0pt}\ {\isacharparenleft}{\kern0pt}{\isasymlambda}{\isacharunderscore}{\kern0pt}{\isachardot}{\kern0pt}\ {\isadigit{1}}{\isacharparenright}{\kern0pt}{\isacharparenright}{\kern0pt}}%
}%
\SNIP{SIGA-Paper-Statements:thm:sgfr-landed-sound-0}{%
\isakeywordONE{thm}\isamarkupfalse%
\ sgfr{\isacharunderscore}{\kern0pt}landed{\isacharunderscore}{\kern0pt}sound%
\isanewline%
}%
\SNIP{SIGA-Paper-Statements:thm:sgfr-landed-sound-1}{%
\isa{\isaconst{sri{\isacharunderscore}{\kern0pt}sound}\ \isaconst{sri{\isacharunderscore}{\kern0pt}nlt}\ \isaconst{sri{\isacharunderscore}{\kern0pt}nR}\ {\isacharbraceleft}{\kern0pt}{\isadigit{1}}{\isadigit{0}}{\isacharbraceright}{\kern0pt}\ {\isacharparenleft}{\kern0pt}{\isasymlambda}{\isacharunderscore}{\kern0pt}{\isachardot}{\kern0pt}\ {\isadigit{1}}{\isacharparenright}{\kern0pt}\ {\isacharparenleft}{\kern0pt}{\isasymlambda}{\isacharunderscore}{\kern0pt}{\isachardot}{\kern0pt}\ {\isadigit{0}}{\isacharparenright}{\kern0pt}\ \isaconst{scs{\isacharunderscore}{\kern0pt}ante}\ {\isacharparenleft}{\kern0pt}\isaconst{sri{\isacharunderscore}{\kern0pt}tab{\isachardot}{\kern0pt}sgf{\isacharunderscore}{\kern0pt}gfix}\ {\isacharbraceleft}{\kern0pt}{\isadigit{1}}{\isadigit{0}}{\isacharbraceright}{\kern0pt}\ {\isacharparenleft}{\kern0pt}{\isasymlambda}{\isacharunderscore}{\kern0pt}{\isachardot}{\kern0pt}\ {\isadigit{1}}{\isacharparenright}{\kern0pt}{\isacharparenright}{\kern0pt}}%
}%
\SNIP{SIGA-Paper-Statements:context:rga+85-0}{%
\isakeywordONE{context}\isamarkupfalse%
\ rga%
}%
\SNIP{SIGA-Paper-Statements:thm:iChkD-def-0}{%
\isakeywordONE{thm}\isamarkupfalse%
\ iChkD{\isacharunderscore}{\kern0pt}def%
\isanewline%
}%
\SNIP{SIGA-Paper-Statements:thm:iChkD-def-1}{%
\isa{\isaconst{iChkD}\ \isavar{Dt}\ \isavar{p}\ \isavar{c}\ {\isasymequiv}\ {\isacharparenleft}{\kern0pt}\isaconst{cmp}\ {\isacharparenleft}{\kern0pt}\isaconst{validChkD}\ \isavar{Dt}{\isacharparenright}{\kern0pt}\ \isactrlbold {\isasymcdot}\ \isavar{p}\ \isactrlbold {\isasymcdot}\ \isavar{p}\ \isactrlbold {\isacharequal}{\kern0pt}\ \isactrlbold n\isaconst{Suc}\ {\isadigit{0}}\ \isactrlbold {\isasymand}\ \isavar{p}\ \isactrlbold {\isasymnoteq}\ \isactrlbold {\isadigit{0}}{\isacharparenright}{\kern0pt}\ \isactrlbold {\isasymand}\ \isaconst{cmp}\ \isaconst{length{\isacharunderscore}{\kern0pt}encIdx}\ \isactrlbold {\isasymcdot}\ \isaconst{cpFst}\ {\isacharparenleft}{\kern0pt}\isaconst{cpFst}\ {\isacharparenleft}{\kern0pt}\isaconst{trmPredR}\ \isavar{p}{\isacharparenright}{\kern0pt}{\isacharparenright}{\kern0pt}\ \isactrlbold {\isasymcdot}\ \isaconst{cpFst}\ {\isacharparenleft}{\kern0pt}\isaconst{cpFst}\ {\isacharparenleft}{\kern0pt}\isaconst{trmPredR}\ \isavar{p}{\isacharparenright}{\kern0pt}{\isacharparenright}{\kern0pt}\ \isactrlbold {\isacharequal}{\kern0pt}\ \isactrlbold {\isadigit{0}}\ \isactrlbold {\isasymand}\ \isaconst{cpSnd}\ {\isacharparenleft}{\kern0pt}\isaconst{cpFst}\ {\isacharparenleft}{\kern0pt}\isaconst{trmPredR}\ \isavar{p}{\isacharparenright}{\kern0pt}{\isacharparenright}{\kern0pt}\ \isactrlbold {\isacharequal}{\kern0pt}\ \isavar{c}}%
}%
\SNIP{SIGA-Paper-Statements:thm:c3RfnI-def-0}{%
\isakeywordONE{thm}\isamarkupfalse%
\ c{\isadigit{3}}RfnI{\isacharunderscore}{\kern0pt}def%
\isanewline%
}%
\SNIP{SIGA-Paper-Statements:thm:c3RfnI-def-1}{%
\isa{\isaconst{c{\isadigit{3}}RfnI}\ \isavar{p}\ \isavar{c}\ {\isasymequiv}\ \isaconst{iChkD}\ {\isacharparenleft}{\kern0pt}\isaconst{drvChkIdxG}\ {\isacharparenleft}{\kern0pt}\isaconst{drvChkList}\ {\isacharat}{\kern0pt}\ {\isacharbrackleft}{\kern0pt}\isaconst{chkGfixIdx}{\isacharbrackright}{\kern0pt}{\isacharparenright}{\kern0pt}{\isacharparenright}{\kern0pt}\ \isavar{p}\ \isavar{c}\ \isactrlbold {\isasymlongrightarrow}\ \isaconst{cmp}\ \isaconst{clScIdx}\ \isactrlbold {\isasymcdot}\ \isactrlbold {\isadigit{0}}\ \isactrlbold {\isasymcdot}\ \isavar{c}\ \isactrlbold {\isasymnoteq}\ \isactrlbold {\isadigit{0}}\ \isactrlbold {\isasymlongrightarrow}\ \isaconst{tV}\ \isaconst{trmTr}\ \isavar{c}\ {\isacharparenleft}{\kern0pt}\isactrlbold n\isaconst{Suc}\ {\isadigit{0}}{\isacharparenright}{\kern0pt}}%
}%
\SNIP{SIGA-Paper-Statements:thm:c3Rfn-def-0}{%
\isakeywordONE{thm}\isamarkupfalse%
\ c{\isadigit{3}}Rfn{\isacharunderscore}{\kern0pt}def%
\isanewline%
}%
\SNIP{SIGA-Paper-Statements:thm:c3Rfn-def-1}{%
\isa{\isaconst{c{\isadigit{3}}Rfn}\ {\isasymequiv}\ \isactrlbold A\ \isactrlbold {\isasymcdot}\ {\isacharparenleft}{\kern0pt}\isactrlbold {\isasymlambda}\isactrlbold A\ \isactrlbold {\isasymcdot}\ {\isacharparenleft}{\kern0pt}\isactrlbold {\isasymlambda}\isaconst{c{\isadigit{3}}RfnI}\ {\isacharparenleft}{\kern0pt}\isaconst{trmVar}\ {\isadigit{1}}{\isacharparenright}{\kern0pt}\ \isactrlbold v\isactrlsub {\isadigit{0}}{\isacharparenright}{\kern0pt}{\isacharparenright}{\kern0pt}}%
}%
\SNIP{SIGA-Paper-Statements:context:c3-exG+4-0}{%
\isakeywordONE{context}\isamarkupfalse%
\ c{\isadigit{3}}{\isacharunderscore}{\kern0pt}exG%
}%
\SNIP{SIGA-Paper-Statements:thm:c3-Rfn-0}{%
\isakeywordONE{thm}\isamarkupfalse%
\ c{\isadigit{3}}{\isacharunderscore}{\kern0pt}Rfn%
\isanewline%
}%
\SNIP{SIGA-Paper-Statements:thm:c3-Rfn-1}{%
\isa{{\isasymemptyset}\ {\isasymturnstile}\ \isaconst{c{\isadigit{3}}Rfn}}%
}%
\SNIP{SIGA-Paper-Statements:context:rga+86-0}{%
\isakeywordONE{context}\isamarkupfalse%
\ rga%
}%
\SNIP{SIGA-Paper-Statements:thm:c3-T-Rfn-0}{%
\isakeywordONE{thm}\isamarkupfalse%
\ c{\isadigit{3}}{\isacharunderscore}{\kern0pt}T{\isacharunderscore}{\kern0pt}Rfn%
\isanewline%
}%
\SNIP{SIGA-Paper-Statements:thm:c3-T-Rfn-1}{%
\isa{\isaconst{prf{\isacharunderscore}{\kern0pt}derives{\isachardot}{\kern0pt}entails}\ {\isacharparenleft}{\kern0pt}\isaconst{sri{\isacharunderscore}{\kern0pt}host{\isachardot}{\kern0pt}sri{\isacharunderscore}{\kern0pt}derives}\ {\isacharbraceleft}{\kern0pt}{\isadigit{1}}{\isadigit{0}}{\isacharcomma}{\kern0pt}\ {\isadigit{1}}{\isadigit{1}}{\isacharbraceright}{\kern0pt}\ \isaconst{c{\isadigit{3}}{\isacharunderscore}{\kern0pt}ar}\ \isaconst{c{\isadigit{3}}{\isacharunderscore}{\kern0pt}ante}\ {\isacharparenleft}{\kern0pt}\isaconst{sri{\isacharunderscore}{\kern0pt}tab{\isachardot}{\kern0pt}sgf{\isacharunderscore}{\kern0pt}gfix}\ {\isacharbraceleft}{\kern0pt}{\isadigit{1}}{\isadigit{0}}{\isacharcomma}{\kern0pt}\ {\isadigit{1}}{\isadigit{1}}{\isacharbraceright}{\kern0pt}\ \isaconst{c{\isadigit{3}}{\isacharunderscore}{\kern0pt}ar}{\isacharparenright}{\kern0pt}\ {\isacharparenleft}{\kern0pt}{\isasymlambda}{\isacharunderscore}{\kern0pt}\ {\isacharunderscore}{\kern0pt}{\isachardot}{\kern0pt}\ {\isacharbrackleft}{\kern0pt}{\isacharbrackright}{\kern0pt}{\isacharparenright}{\kern0pt}{\isacharparenright}{\kern0pt}\ {\isasymemptyset}\ \isaconst{c{\isadigit{3}}Rfn}}%
}%
\SNIP{SIGA-Paper-Statements:thm:c3-ConIGA-of-Rfn-0}{%
\isakeywordONE{thm}\isamarkupfalse%
\ c{\isadigit{3}}{\isacharunderscore}{\kern0pt}ConIGA{\isacharunderscore}{\kern0pt}of{\isacharunderscore}{\kern0pt}Rfn%
\isanewline%
}%
\SNIP{SIGA-Paper-Statements:thm:c3-ConIGA-of-Rfn-1}{%
\isa{\isaconst{c{\isadigit{3}}Rfn}\ {\isasymtriangleright}\ {\isasymemptyset}\ {\isasymturnstile}\ \isaconst{ConIGA}}%
}%
\SNIP{SIGA-Paper-Statements:thm:c3-Rfn-not-iga-0}{%
\isakeywordONE{thm}\isamarkupfalse%
\ c{\isadigit{3}}{\isacharunderscore}{\kern0pt}Rfn{\isacharunderscore}{\kern0pt}not{\isacharunderscore}{\kern0pt}iga%
\isanewline%
}%
\SNIP{SIGA-Paper-Statements:thm:c3-Rfn-not-iga-1}{%
\isa{{\isasymnot}\ \isaconst{prf{\isacharunderscore}{\kern0pt}derives{\isachardot}{\kern0pt}entails}\ \isaconst{gi{\isachardot}{\kern0pt}derives}\ {\isasymemptyset}\ \isaconst{c{\isadigit{3}}Rfn}}%
}%
\SNIP{SIGA-Paper-Statements:thm:c3-Rfn-sep-0}{%
\isakeywordONE{thm}\isamarkupfalse%
\ c{\isadigit{3}}{\isacharunderscore}{\kern0pt}Rfn{\isacharunderscore}{\kern0pt}sep%
\isanewline%
}%
\SNIP{SIGA-Paper-Statements:thm:c3-Rfn-sep-1}{%
\isa{\isaconst{prf{\isacharunderscore}{\kern0pt}derives{\isachardot}{\kern0pt}entails}\ {\isacharparenleft}{\kern0pt}\isaconst{sri{\isacharunderscore}{\kern0pt}host{\isachardot}{\kern0pt}sri{\isacharunderscore}{\kern0pt}derives}\ {\isacharbraceleft}{\kern0pt}{\isadigit{1}}{\isadigit{0}}{\isacharcomma}{\kern0pt}\ {\isadigit{1}}{\isadigit{1}}{\isacharbraceright}{\kern0pt}\ \isaconst{c{\isadigit{3}}{\isacharunderscore}{\kern0pt}ar}\ \isaconst{c{\isadigit{3}}{\isacharunderscore}{\kern0pt}ante}\ {\isacharparenleft}{\kern0pt}\isaconst{sri{\isacharunderscore}{\kern0pt}tab{\isachardot}{\kern0pt}sgf{\isacharunderscore}{\kern0pt}gfix}\ {\isacharbraceleft}{\kern0pt}{\isadigit{1}}{\isadigit{0}}{\isacharcomma}{\kern0pt}\ {\isadigit{1}}{\isadigit{1}}{\isacharbraceright}{\kern0pt}\ \isaconst{c{\isadigit{3}}{\isacharunderscore}{\kern0pt}ar}{\isacharparenright}{\kern0pt}\ {\isacharparenleft}{\kern0pt}{\isasymlambda}{\isacharunderscore}{\kern0pt}\ {\isacharunderscore}{\kern0pt}{\isachardot}{\kern0pt}\ {\isacharbrackleft}{\kern0pt}{\isacharbrackright}{\kern0pt}{\isacharparenright}{\kern0pt}{\isacharparenright}{\kern0pt}\ {\isasymemptyset}\ \isaconst{c{\isadigit{3}}Rfn}\ {\isasymand}\ {\isasymnot}\ \isaconst{prf{\isacharunderscore}{\kern0pt}derives{\isachardot}{\kern0pt}entails}\ \isaconst{gi{\isachardot}{\kern0pt}derives}\ {\isasymemptyset}\ \isaconst{c{\isadigit{3}}Rfn}}%
}%
\SNIP{SIGA-Paper-Statements:thm:c3-root-preG-0}{%
\isakeywordONE{thm}\isamarkupfalse%
\ c{\isadigit{3}}{\isacharunderscore}{\kern0pt}root{\isacharunderscore}{\kern0pt}preG%
\isanewline%
}%
\SNIP{SIGA-Paper-Statements:thm:c3-root-preG-1}{%
\isa{{\isasymlbrakk}\isavar{{\isasymGamma}}\ {\isasymturnstile}\ \isavar{p}\ \isactrlbold N{\isacharsemicolon}{\kern0pt}\ \isavar{{\isasymGamma}}\ {\isasymturnstile}\ \isavar{c}\ \isactrlbold N{\isacharsemicolon}{\kern0pt}\ \isavar{{\isasymGamma}}\ {\isasymturnstile}\ \isaconst{iChkD}\ {\isacharparenleft}{\kern0pt}\isaconst{drvChkIdxG}\ {\isacharparenleft}{\kern0pt}\isaconst{drvChkList}\ {\isacharat}{\kern0pt}\ {\isacharbrackleft}{\kern0pt}\isaconst{chkGfixIdx}{\isacharbrackright}{\kern0pt}{\isacharparenright}{\kern0pt}{\isacharparenright}{\kern0pt}\ \isavar{p}\ \isavar{c}{\isacharsemicolon}{\kern0pt}\ \isavar{{\isasymGamma}}\ {\isasymturnstile}\ \isaconst{cmp}\ \isaconst{clScIdx}\ \isactrlbold {\isasymcdot}\ \isactrlbold {\isadigit{0}}\ \isactrlbold {\isasymcdot}\ \isavar{c}\ \isactrlbold {\isasymnoteq}\ \isactrlbold {\isadigit{0}}{\isasymrbrakk}\ {\isasymLongrightarrow}\ \isavar{{\isasymGamma}}\ {\isasymturnstile}\ \isaconst{cmp}\ {\isacharparenleft}{\kern0pt}\isaconst{validChkD}\ {\isacharparenleft}{\kern0pt}\isaconst{drvChkIdxG}\ {\isacharparenleft}{\kern0pt}\isaconst{drvChkList}\ {\isacharat}{\kern0pt}\ {\isacharbrackleft}{\kern0pt}\isaconst{chkGfixIdx}{\isacharbrackright}{\kern0pt}{\isacharparenright}{\kern0pt}{\isacharparenright}{\kern0pt}{\isacharparenright}{\kern0pt}\ \isactrlbold {\isasymcdot}\ \isavar{p}\ \isactrlbold {\isasymcdot}\ \isavar{p}\ \isactrlbold {\isacharequal}{\kern0pt}\ \isactrlbold n\isaconst{Suc}\ {\isadigit{0}}\isasep\isanewline
}%
\SNIP{SIGA-Paper-Statements:thm:c3-root-preG-2}{%
{\isasymlbrakk}\isavar{{\isasymGamma}}\ {\isasymturnstile}\ \isavar{p}\ \isactrlbold N{\isacharsemicolon}{\kern0pt}\ \isavar{{\isasymGamma}}\ {\isasymturnstile}\ \isavar{c}\ \isactrlbold N{\isacharsemicolon}{\kern0pt}\ \isavar{{\isasymGamma}}\ {\isasymturnstile}\ \isaconst{iChkD}\ {\isacharparenleft}{\kern0pt}\isaconst{drvChkIdxG}\ {\isacharparenleft}{\kern0pt}\isaconst{drvChkList}\ {\isacharat}{\kern0pt}\ {\isacharbrackleft}{\kern0pt}\isaconst{chkGfixIdx}{\isacharbrackright}{\kern0pt}{\isacharparenright}{\kern0pt}{\isacharparenright}{\kern0pt}\ \isavar{p}\ \isavar{c}{\isacharsemicolon}{\kern0pt}\ \isavar{{\isasymGamma}}\ {\isasymturnstile}\ \isaconst{cmp}\ \isaconst{clScIdx}\ \isactrlbold {\isasymcdot}\ \isactrlbold {\isadigit{0}}\ \isactrlbold {\isasymcdot}\ \isavar{c}\ \isactrlbold {\isasymnoteq}\ \isactrlbold {\isadigit{0}}{\isasymrbrakk}\ {\isasymLongrightarrow}\ \isavar{{\isasymGamma}}\ {\isasymturnstile}\ \isaconst{gapSub}\ {\isacharparenleft}{\kern0pt}\isactrlbold S\ \isactrlbold {\isadigit{0}}{\isacharparenright}{\kern0pt}\ {\isacharparenleft}{\kern0pt}\isaconst{cmp}\ \isaconst{length{\isacharunderscore}{\kern0pt}encIdx}\ \isactrlbold {\isasymcdot}\ \isavar{p}\ \isactrlbold {\isasymcdot}\ \isavar{p}{\isacharparenright}{\kern0pt}\ \isactrlbold {\isacharequal}{\kern0pt}\ \isactrlbold {\isadigit{0}}\isasep\isanewline
}%
\SNIP{SIGA-Paper-Statements:thm:c3-root-preG-3}{%
{\isasymlbrakk}\isavar{{\isasymGamma}}\ {\isasymturnstile}\ \isavar{p}\ \isactrlbold N{\isacharsemicolon}{\kern0pt}\ \isavar{{\isasymGamma}}\ {\isasymturnstile}\ \isavar{c}\ \isactrlbold N{\isacharsemicolon}{\kern0pt}\ \isavar{{\isasymGamma}}\ {\isasymturnstile}\ \isaconst{iChkD}\ {\isacharparenleft}{\kern0pt}\isaconst{drvChkIdxG}\ {\isacharparenleft}{\kern0pt}\isaconst{drvChkList}\ {\isacharat}{\kern0pt}\ {\isacharbrackleft}{\kern0pt}\isaconst{chkGfixIdx}{\isacharbrackright}{\kern0pt}{\isacharparenright}{\kern0pt}{\isacharparenright}{\kern0pt}\ \isavar{p}\ \isavar{c}{\isacharsemicolon}{\kern0pt}\ \isavar{{\isasymGamma}}\ {\isasymturnstile}\ \isaconst{cmp}\ \isaconst{clScIdx}\ \isactrlbold {\isasymcdot}\ \isactrlbold {\isadigit{0}}\ \isactrlbold {\isasymcdot}\ \isavar{c}\ \isactrlbold {\isasymnoteq}\ \isactrlbold {\isadigit{0}}{\isasymrbrakk}\ {\isasymLongrightarrow}\ \isavar{{\isasymGamma}}\ {\isasymturnstile}\ \isaconst{lstIdx}\ \isavar{p}\ \isactrlbold {\isadigit{0}}\ \isactrlbold {\isacharequal}{\kern0pt}\ \isaconst{cpFst}\ {\isacharparenleft}{\kern0pt}\isaconst{trmPredR}\ \isavar{p}{\isacharparenright}{\kern0pt}\isasep\isanewline
}%
\SNIP{SIGA-Paper-Statements:thm:c3-root-preG-4}{%
{\isasymlbrakk}\isavar{{\isasymGamma}}\ {\isasymturnstile}\ \isavar{p}\ \isactrlbold N{\isacharsemicolon}{\kern0pt}\ \isavar{{\isasymGamma}}\ {\isasymturnstile}\ \isavar{c}\ \isactrlbold N{\isacharsemicolon}{\kern0pt}\ \isavar{{\isasymGamma}}\ {\isasymturnstile}\ \isaconst{iChkD}\ {\isacharparenleft}{\kern0pt}\isaconst{drvChkIdxG}\ {\isacharparenleft}{\kern0pt}\isaconst{drvChkList}\ {\isacharat}{\kern0pt}\ {\isacharbrackleft}{\kern0pt}\isaconst{chkGfixIdx}{\isacharbrackright}{\kern0pt}{\isacharparenright}{\kern0pt}{\isacharparenright}{\kern0pt}\ \isavar{p}\ \isavar{c}{\isacharsemicolon}{\kern0pt}\ \isavar{{\isasymGamma}}\ {\isasymturnstile}\ \isaconst{cmp}\ \isaconst{clScIdx}\ \isactrlbold {\isasymcdot}\ \isactrlbold {\isadigit{0}}\ \isactrlbold {\isasymcdot}\ \isavar{c}\ \isactrlbold {\isasymnoteq}\ \isactrlbold {\isadigit{0}}{\isasymrbrakk}\ {\isasymLongrightarrow}\ \isavar{{\isasymGamma}}\ {\isasymturnstile}\ \isaconst{cpFst}\ {\isacharparenleft}{\kern0pt}\isaconst{trmPredR}\ \isavar{p}{\isacharparenright}{\kern0pt}\ \isactrlbold N\isasep\isanewline
}%
\SNIP{SIGA-Paper-Statements:thm:c3-root-preG-5}{%
{\isasymlbrakk}\isavar{{\isasymGamma}}\ {\isasymturnstile}\ \isavar{p}\ \isactrlbold N{\isacharsemicolon}{\kern0pt}\ \isavar{{\isasymGamma}}\ {\isasymturnstile}\ \isavar{c}\ \isactrlbold N{\isacharsemicolon}{\kern0pt}\ \isavar{{\isasymGamma}}\ {\isasymturnstile}\ \isaconst{iChkD}\ {\isacharparenleft}{\kern0pt}\isaconst{drvChkIdxG}\ {\isacharparenleft}{\kern0pt}\isaconst{drvChkList}\ {\isacharat}{\kern0pt}\ {\isacharbrackleft}{\kern0pt}\isaconst{chkGfixIdx}{\isacharbrackright}{\kern0pt}{\isacharparenright}{\kern0pt}{\isacharparenright}{\kern0pt}\ \isavar{p}\ \isavar{c}{\isacharsemicolon}{\kern0pt}\ \isavar{{\isasymGamma}}\ {\isasymturnstile}\ \isaconst{cmp}\ \isaconst{clScIdx}\ \isactrlbold {\isasymcdot}\ \isactrlbold {\isadigit{0}}\ \isactrlbold {\isasymcdot}\ \isavar{c}\ \isactrlbold {\isasymnoteq}\ \isactrlbold {\isadigit{0}}{\isasymrbrakk}\ {\isasymLongrightarrow}\ \isavar{{\isasymGamma}}\ {\isasymturnstile}\ \isaconst{cmp}\ \isaconst{length{\isacharunderscore}{\kern0pt}encIdx}\ \isactrlbold {\isasymcdot}\ \isaconst{cpFst}\ {\isacharparenleft}{\kern0pt}\isaconst{cpFst}\ {\isacharparenleft}{\kern0pt}\isaconst{trmPredR}\ \isavar{p}{\isacharparenright}{\kern0pt}{\isacharparenright}{\kern0pt}\ \isactrlbold {\isasymcdot}\ \isaconst{cpFst}\ {\isacharparenleft}{\kern0pt}\isaconst{cpFst}\ {\isacharparenleft}{\kern0pt}\isaconst{trmPredR}\ \isavar{p}{\isacharparenright}{\kern0pt}{\isacharparenright}{\kern0pt}\ \isactrlbold {\isacharequal}{\kern0pt}\ \isactrlbold {\isadigit{0}}\isasep\isanewline
}%
\SNIP{SIGA-Paper-Statements:thm:c3-root-preG-6}{%
{\isasymlbrakk}\isavar{{\isasymGamma}}\ {\isasymturnstile}\ \isavar{p}\ \isactrlbold N{\isacharsemicolon}{\kern0pt}\ \isavar{{\isasymGamma}}\ {\isasymturnstile}\ \isavar{c}\ \isactrlbold N{\isacharsemicolon}{\kern0pt}\ \isavar{{\isasymGamma}}\ {\isasymturnstile}\ \isaconst{iChkD}\ {\isacharparenleft}{\kern0pt}\isaconst{drvChkIdxG}\ {\isacharparenleft}{\kern0pt}\isaconst{drvChkList}\ {\isacharat}{\kern0pt}\ {\isacharbrackleft}{\kern0pt}\isaconst{chkGfixIdx}{\isacharbrackright}{\kern0pt}{\isacharparenright}{\kern0pt}{\isacharparenright}{\kern0pt}\ \isavar{p}\ \isavar{c}{\isacharsemicolon}{\kern0pt}\ \isavar{{\isasymGamma}}\ {\isasymturnstile}\ \isaconst{cmp}\ \isaconst{clScIdx}\ \isactrlbold {\isasymcdot}\ \isactrlbold {\isadigit{0}}\ \isactrlbold {\isasymcdot}\ \isavar{c}\ \isactrlbold {\isasymnoteq}\ \isactrlbold {\isadigit{0}}{\isasymrbrakk}\ {\isasymLongrightarrow}\ \isavar{{\isasymGamma}}\ {\isasymturnstile}\ \isaconst{cmp}\ \isaconst{clScIdx}\ \isactrlbold {\isasymcdot}\ \isactrlbold {\isadigit{0}}\ \isactrlbold {\isasymcdot}\ \isaconst{cpSnd}\ {\isacharparenleft}{\kern0pt}\isaconst{cpFst}\ {\isacharparenleft}{\kern0pt}\isaconst{trmPredR}\ \isavar{p}{\isacharparenright}{\kern0pt}{\isacharparenright}{\kern0pt}\ \isactrlbold {\isasymnoteq}\ \isactrlbold {\isadigit{0}}\isasep\isanewline
}%
\SNIP{SIGA-Paper-Statements:thm:c3-root-preG-7}{%
{\isasymlbrakk}\isavar{{\isasymGamma}}\ {\isasymturnstile}\ \isavar{p}\ \isactrlbold N{\isacharsemicolon}{\kern0pt}\ \isavar{{\isasymGamma}}\ {\isasymturnstile}\ \isavar{c}\ \isactrlbold N{\isacharsemicolon}{\kern0pt}\ \isavar{{\isasymGamma}}\ {\isasymturnstile}\ \isaconst{iChkD}\ {\isacharparenleft}{\kern0pt}\isaconst{drvChkIdxG}\ {\isacharparenleft}{\kern0pt}\isaconst{drvChkList}\ {\isacharat}{\kern0pt}\ {\isacharbrackleft}{\kern0pt}\isaconst{chkGfixIdx}{\isacharbrackright}{\kern0pt}{\isacharparenright}{\kern0pt}{\isacharparenright}{\kern0pt}\ \isavar{p}\ \isavar{c}{\isacharsemicolon}{\kern0pt}\ \isavar{{\isasymGamma}}\ {\isasymturnstile}\ \isaconst{cmp}\ \isaconst{clScIdx}\ \isactrlbold {\isasymcdot}\ \isactrlbold {\isadigit{0}}\ \isactrlbold {\isasymcdot}\ \isavar{c}\ \isactrlbold {\isasymnoteq}\ \isactrlbold {\isadigit{0}}{\isasymrbrakk}\ {\isasymLongrightarrow}\ \isavar{{\isasymGamma}}\ {\isasymturnstile}\ \isaconst{iSubM}\ \isactrlbold {\isadigit{0}}\ {\isacharparenleft}{\kern0pt}\isaconst{cpSnd}\ {\isacharparenleft}{\kern0pt}\isaconst{cpFst}\ {\isacharparenleft}{\kern0pt}\isaconst{trmPredR}\ \isavar{p}{\isacharparenright}{\kern0pt}{\isacharparenright}{\kern0pt}{\isacharparenright}{\kern0pt}\ \isactrlbold {\isacharequal}{\kern0pt}\ \isavar{c}}%
}%
\SNIP{SIGA-Paper-Statements:context:rga+87-0}{%
\isakeywordONE{context}\isamarkupfalse%
\ rga%
}%
\SNIP{SIGA-Paper-Statements:thm:oOCKB-def-0}{%
\isakeywordONE{thm}\isamarkupfalse%
\ oOCKB{\isacharunderscore}{\kern0pt}def%
\isanewline%
}%
\SNIP{SIGA-Paper-Statements:thm:oOCKB-def-1}{%
\isa{\isaconst{oOCKB}\ \isavar{k}\ \isavar{y}\ \isavar{x}\ {\isasymequiv}\ \isaconst{oOCB}\ \isavar{y}\ \isavar{x}\ \isactrlbold {\isasymand}\ \isactrlbold {\isasymnot}\isaconst{cmp}\ \isaconst{oLvbIdx}\ \isactrlbold {\isasymcdot}\ {\isacharparenleft}{\kern0pt}\isactrlbold n\isavar{k}{\isacharparenright}{\kern0pt}\ \isactrlbold {\isasymcdot}\ \isavar{y}\ \isactrlbold {\isacharequal}{\kern0pt}\ \isactrlbold {\isadigit{0}}\ \isactrlbold {\isasymand}\ \isactrlbold {\isasymnot}\isaconst{cmp}\ \isaconst{oLvbIdx}\ \isactrlbold {\isasymcdot}\ {\isacharparenleft}{\kern0pt}\isactrlbold n\isavar{k}{\isacharparenright}{\kern0pt}\ \isactrlbold {\isasymcdot}\ \isavar{x}\ \isactrlbold {\isacharequal}{\kern0pt}\ \isactrlbold {\isadigit{0}}}%
}%
\SNIP{SIGA-Paper-Statements:thm:sgcLit-def-0}{%
\isakeywordONE{thm}\isamarkupfalse%
\ sgcLit{\isacharunderscore}{\kern0pt}def%
\isanewline%
}%
\SNIP{SIGA-Paper-Statements:thm:sgcLit-def-1}{%
\isa{\isaconst{sgcLit}\ \isavar{k}\ {\isasymequiv}\ \isaconst{allq}\ {\isacharparenleft}{\kern0pt}\isaconst{exq}\ {\isacharparenleft}{\kern0pt}\isaconst{cmp}\ {\isacharparenleft}{\kern0pt}\isaconst{oSeqIdx}\ \isavar{k}{\isacharparenright}{\kern0pt}\ \isactrlbold {\isasymcdot}\ \isaconst{trmVar}\ {\isadigit{1}}\ \isactrlbold {\isasymcdot}\ \isactrlbold v\isactrlsub {\isadigit{0}}\ \isactrlbold {\isacharequal}{\kern0pt}\ \isactrlbold {\isadigit{0}}{\isacharparenright}{\kern0pt}{\isacharparenright}{\kern0pt}}%
}%
\SNIP{SIGA-Paper-Statements:thm:sgbb-lt-0}{%
\isakeywordONE{thm}\isamarkupfalse%
\ sgbb{\isacharunderscore}{\kern0pt}lt%
\isanewline%
}%
\SNIP{SIGA-Paper-Statements:thm:sgbb-lt-1}{%
\isa{{\isasymlbrakk}\isavar{{\isasymGamma}}\ {\isasymturnstile}\ \isavar{y}\ \isactrlbold N{\isacharsemicolon}{\kern0pt}\ \isavar{{\isasymGamma}}\ {\isasymturnstile}\ \isavar{x}\ \isactrlbold N{\isacharsemicolon}{\kern0pt}\ \isavar{{\isasymGamma}}\ {\isasymturnstile}\ \isactrlbold {\isasymnot}\isaconst{cmp}\ \isaconst{oLvbIdx}\ \isactrlbold {\isasymcdot}\ {\isacharparenleft}{\kern0pt}\isactrlbold n\isaconst{Suc}\ {\isadigit{0}}{\isacharparenright}{\kern0pt}\ \isactrlbold {\isasymcdot}\ \isavar{y}\ \isactrlbold {\isacharequal}{\kern0pt}\ \isactrlbold {\isadigit{0}}{\isacharsemicolon}{\kern0pt}\ \isavar{{\isasymGamma}}\ {\isasymturnstile}\ \isactrlbold {\isasymnot}\isaconst{cmp}\ \isaconst{oLvbIdx}\ \isactrlbold {\isasymcdot}\ {\isacharparenleft}{\kern0pt}\isactrlbold n\isaconst{Suc}\ {\isadigit{0}}{\isacharparenright}{\kern0pt}\ \isactrlbold {\isasymcdot}\ \isavar{x}\ \isactrlbold {\isacharequal}{\kern0pt}\ \isactrlbold {\isadigit{0}}{\isacharsemicolon}{\kern0pt}\ \isavar{{\isasymGamma}}\ {\isasymturnstile}\ \isaconst{cmp}\ \isaconst{o{\isadigit{3}}Idx}\ \isactrlbold {\isasymcdot}\ \isavar{y}\ \isactrlbold {\isasymcdot}\ \isavar{x}\ \isactrlbold {\isacharequal}{\kern0pt}\ \isactrlbold {\isadigit{0}}{\isasymrbrakk}\ {\isasymLongrightarrow}\ \isavar{{\isasymGamma}}\ {\isasymturnstile}\ \isactrlbold {\isasymnot}\isaconst{cmp}\ \isaconst{prBLt}\ \isactrlbold {\isasymcdot}\ {\isacharparenleft}{\kern0pt}\isaconst{cmp}\ \isaconst{otCanIdx}\ \isactrlbold {\isasymcdot}\ \isactrlbold {\isadigit{0}}\ \isactrlbold {\isasymcdot}\ \isavar{y}{\isacharparenright}{\kern0pt}\ \isactrlbold {\isasymcdot}\ {\isacharparenleft}{\kern0pt}\isaconst{cmp}\ \isaconst{otCanIdx}\ \isactrlbold {\isasymcdot}\ \isactrlbold {\isadigit{0}}\ \isactrlbold {\isasymcdot}\ \isavar{x}{\isacharparenright}{\kern0pt}\ \isactrlbold {\isacharequal}{\kern0pt}\ \isactrlbold {\isadigit{0}}}%
}%
\SNIP{SIGA-Paper-Statements:thm:sgbb-cnt-0}{%
\isakeywordONE{thm}\isamarkupfalse%
\ sgbb{\isacharunderscore}{\kern0pt}cnt%
\isanewline%
}%
\SNIP{SIGA-Paper-Statements:thm:sgbb-cnt-1}{%
\isa{{\isasymlbrakk}\isavar{{\isasymGamma}}\ {\isasymturnstile}\ \isavar{z}\ \isactrlbold N{\isacharsemicolon}{\kern0pt}\ \isavar{{\isasymGamma}}\ {\isasymturnstile}\ \isactrlbold {\isasymnot}\isaconst{cmp}\ \isaconst{oCntIdx}\ \isactrlbold {\isasymcdot}\ \isactrlbold {\isadigit{0}}\ \isactrlbold {\isasymcdot}\ \isavar{z}\ \isactrlbold {\isacharequal}{\kern0pt}\ \isactrlbold {\isadigit{0}}{\isasymrbrakk}\ {\isasymLongrightarrow}\ \isavar{{\isasymGamma}}\ {\isasymturnstile}\ \isactrlbold {\isasymnot}\isaconst{cmp}\ \isaconst{prBCnt}\ \isactrlbold {\isasymcdot}\ {\isacharparenleft}{\kern0pt}\isaconst{cmp}\ \isaconst{otCanIdx}\ \isactrlbold {\isasymcdot}\ \isactrlbold {\isadigit{0}}\ \isactrlbold {\isasymcdot}\ \isavar{z}{\isacharparenright}{\kern0pt}\ \isactrlbold {\isasymcdot}\ \isactrlbold {\isadigit{0}}\ \isactrlbold {\isacharequal}{\kern0pt}\ \isactrlbold {\isadigit{0}}}%
}%
\SNIP{SIGA-Paper-Statements:thm:sgbb-gb-0}{%
\isakeywordONE{thm}\isamarkupfalse%
\ sgbb{\isacharunderscore}{\kern0pt}gb%
\isanewline%
}%
\SNIP{SIGA-Paper-Statements:thm:sgbb-gb-1}{%
\isa{{\isasymlbrakk}\isavar{{\isasymGamma}}\ {\isasymturnstile}\ \isavar{u}\ \isactrlbold N{\isacharsemicolon}{\kern0pt}\ \isavar{{\isasymGamma}}\ {\isasymturnstile}\ \isavar{c}\ \isactrlbold N{\isacharsemicolon}{\kern0pt}\ \isavar{{\isasymGamma}}\ {\isasymturnstile}\ \isavar{x}\ \isactrlbold N{\isacharsemicolon}{\kern0pt}\ \isavar{{\isasymGamma}}\ {\isasymturnstile}\ \isaconst{gapSub}\ \isavar{u}\ {\isacharparenleft}{\kern0pt}\isactrlbold n\isaconst{Suc}\ {\isadigit{0}}{\isacharparenright}{\kern0pt}\ \isactrlbold {\isacharequal}{\kern0pt}\ \isactrlbold {\isadigit{0}}{\isacharsemicolon}{\kern0pt}\ \isavar{{\isasymGamma}}\ {\isasymturnstile}\ \isactrlbold {\isasymnot}\isaconst{cmp}\ \isaconst{oLvbIdx}\ \isactrlbold {\isasymcdot}\ {\isacharparenleft}{\kern0pt}\isactrlbold n\isaconst{Suc}\ {\isadigit{0}}{\isacharparenright}{\kern0pt}\ \isactrlbold {\isasymcdot}\ \isavar{c}\ \isactrlbold {\isacharequal}{\kern0pt}\ \isactrlbold {\isadigit{0}}{\isacharsemicolon}{\kern0pt}\ \isavar{{\isasymGamma}}\ {\isasymturnstile}\ \isactrlbold {\isasymnot}\isaconst{cmp}\ \isaconst{oLvbIdx}\ \isactrlbold {\isasymcdot}\ {\isacharparenleft}{\kern0pt}\isactrlbold n\isaconst{Suc}\ {\isadigit{0}}{\isacharparenright}{\kern0pt}\ \isactrlbold {\isasymcdot}\ \isavar{x}\ \isactrlbold {\isacharequal}{\kern0pt}\ \isactrlbold {\isadigit{0}}{\isacharsemicolon}{\kern0pt}\ \isavar{{\isasymGamma}}\ {\isasymturnstile}\ \isactrlbold {\isasymnot}\isaconst{cmp}\ \isaconst{gbIdx}\ \isactrlbold {\isasymcdot}\ \isaconst{cpPair}\ \isavar{u}\ \isavar{c}\ \isactrlbold {\isasymcdot}\ \isavar{x}\ \isactrlbold {\isacharequal}{\kern0pt}\ \isactrlbold {\isadigit{0}}{\isasymrbrakk}\ {\isasymLongrightarrow}\ \isavar{{\isasymGamma}}\ {\isasymturnstile}\ \isactrlbold {\isasymnot}\isaconst{cmp}\ \isaconst{prBGb}\ \isactrlbold {\isasymcdot}\ \isaconst{cpPair}\ \isavar{u}\ {\isacharparenleft}{\kern0pt}\isaconst{cmp}\ \isaconst{otCanIdx}\ \isactrlbold {\isasymcdot}\ \isactrlbold {\isadigit{0}}\ \isactrlbold {\isasymcdot}\ \isavar{c}{\isacharparenright}{\kern0pt}\ \isactrlbold {\isasymcdot}\ {\isacharparenleft}{\kern0pt}\isaconst{cmp}\ \isaconst{otCanIdx}\ \isactrlbold {\isasymcdot}\ \isactrlbold {\isadigit{0}}\ \isactrlbold {\isasymcdot}\ \isavar{x}{\isacharparenright}{\kern0pt}\ \isactrlbold {\isacharequal}{\kern0pt}\ \isactrlbold {\isadigit{0}}}%
}%
\SNIP{SIGA-Paper-Statements:thm:sgbb-val-0}{%
\isakeywordONE{thm}\isamarkupfalse%
\ sgbb{\isacharunderscore}{\kern0pt}val%
\isanewline%
}%
\SNIP{SIGA-Paper-Statements:thm:sgbb-val-1}{%
\isa{{\isasymlbrakk}\isavar{{\isasymGamma}}\ {\isasymturnstile}\ \isavar{z}\ \isactrlbold N{\isacharsemicolon}{\kern0pt}\ \isavar{{\isasymGamma}}\ {\isasymturnstile}\ \isactrlbold {\isasymnot}\isaconst{cmp}\ \isaconst{oLvbIdx}\ \isactrlbold {\isasymcdot}\ {\isacharparenleft}{\kern0pt}\isactrlbold n\isaconst{Suc}\ {\isadigit{0}}{\isacharparenright}{\kern0pt}\ \isactrlbold {\isasymcdot}\ \isavar{z}\ \isactrlbold {\isacharequal}{\kern0pt}\ \isactrlbold {\isadigit{0}}{\isacharsemicolon}{\kern0pt}\ \isavar{{\isasymGamma}}\ {\isasymturnstile}\ \isactrlbold {\isasymnot}\isaconst{cmp}\ \isaconst{isOTIdx}\ \isactrlbold {\isasymcdot}\ \isactrlbold {\isadigit{0}}\ \isactrlbold {\isasymcdot}\ \isavar{z}\ \isactrlbold {\isacharequal}{\kern0pt}\ \isactrlbold {\isadigit{0}}{\isasymrbrakk}\ {\isasymLongrightarrow}\ \isavar{{\isasymGamma}}\ {\isasymturnstile}\ \isactrlbold {\isasymnot}\isaconst{cmp}\ \isaconst{prBV}\ \isactrlbold {\isasymcdot}\ {\isacharparenleft}{\kern0pt}\isaconst{cmp}\ \isaconst{otCanIdx}\ \isactrlbold {\isasymcdot}\ \isactrlbold {\isadigit{0}}\ \isactrlbold {\isasymcdot}\ \isavar{z}{\isacharparenright}{\kern0pt}\ \isactrlbold {\isasymcdot}\ \isactrlbold {\isadigit{0}}\ \isactrlbold {\isacharequal}{\kern0pt}\ \isactrlbold {\isadigit{0}}}%
}%
\SNIP{SIGA-Paper-Statements:thm:sgbb-transport-0}{%
\isakeywordONE{thm}\isamarkupfalse%
\ sgbb{\isacharunderscore}{\kern0pt}transport%
\isanewline%
}%
\SNIP{SIGA-Paper-Statements:thm:sgbb-transport-1}{%
\isa{{\isasymlbrakk}\isavar{{\isasymGamma}}\ {\isasymturnstile}\ \isavar{y}\ \isactrlbold N{\isacharsemicolon}{\kern0pt}\ \isavar{{\isasymGamma}}\ {\isasymturnstile}\ \isavar{x}\ \isactrlbold N{\isacharsemicolon}{\kern0pt}\ \isavar{{\isasymGamma}}\ {\isasymturnstile}\ \isaconst{oOCKB}\ {\isadigit{1}}\ \isavar{y}\ \isavar{x}{\isasymrbrakk}\ {\isasymLongrightarrow}\ \isavar{{\isasymGamma}}\ {\isasymturnstile}\ \isaconst{bOCB}\ {\isacharparenleft}{\kern0pt}\isaconst{cmp}\ \isaconst{otCanIdx}\ \isactrlbold {\isasymcdot}\ \isactrlbold {\isadigit{0}}\ \isactrlbold {\isasymcdot}\ \isavar{y}{\isacharparenright}{\kern0pt}\ {\isacharparenleft}{\kern0pt}\isaconst{cmp}\ \isaconst{otCanIdx}\ \isactrlbold {\isasymcdot}\ \isactrlbold {\isadigit{0}}\ \isactrlbold {\isasymcdot}\ \isavar{x}{\isacharparenright}{\kern0pt}}%
}%
\SNIP{SIGA-Paper-Statements:context:gcalc-gfix+3-0}{%
\isakeywordONE{context}\isamarkupfalse%
\ gcalc{\isacharunderscore}{\kern0pt}gfix%
}%
\SNIP{SIGA-Paper-Statements:thm:sgbb-g-WF-img-0}{%
\isakeywordONE{thm}\isamarkupfalse%
\ sgbb{\isacharunderscore}{\kern0pt}g{\isacharunderscore}{\kern0pt}WF{\isacharunderscore}{\kern0pt}img%
\isanewline%
}%
\SNIP{SIGA-Paper-Statements:thm:sgbb-g-WF-img-1}{%
\isa{{\isasymlbrakk}\isaconst{wfc}\ \isavar{{\isasymGamma}}{\isacharsemicolon}{\kern0pt}\ \isaconst{Syntax{\isacharunderscore}{\kern0pt}Term{\isachardot}{\kern0pt}closed}\ \isavar{R}{\isacharsemicolon}{\kern0pt}\ \isaconst{wft}\ \isavar{R}{\isacharsemicolon}{\kern0pt}\ \isaconst{Syntax{\isacharunderscore}{\kern0pt}Term{\isachardot}{\kern0pt}closed}\ \isavar{R{\isacharprime}{\kern0pt}}{\isacharsemicolon}{\kern0pt}\ \isaconst{wft}\ \isavar{R{\isacharprime}{\kern0pt}}{\isacharsemicolon}{\kern0pt}\ \isaconst{Syntax{\isacharunderscore}{\kern0pt}Term{\isachardot}{\kern0pt}closed}\ \isavar{F}{\isacharsemicolon}{\kern0pt}\ \isaconst{wft}\ \isavar{F}{\isacharsemicolon}{\kern0pt}\ {\isasymAnd}\isabound{{\isasymDelta}}\ \isabound{y}{\isachardot}{\kern0pt}\ \isabound{{\isasymDelta}}\ {\isasymturnstile}\ \isabound{y}\ \isactrlbold N\ {\isasymLongrightarrow}\ \isabound{{\isasymDelta}}\ {\isasymturnstile}\ \isavar{F}\ \isactrlbold {\isasymcdot}\ \isabound{y}\ \isactrlbold N{\isacharsemicolon}{\kern0pt}\ {\isasymAnd}\isabound{{\isasymDelta}}\ \isabound{y}\ \isabound{x}{\isachardot}{\kern0pt}\ {\isasymlbrakk}\isabound{{\isasymDelta}}\ {\isasymturnstile}\ \isabound{y}\ \isactrlbold N{\isacharsemicolon}{\kern0pt}\ \isabound{{\isasymDelta}}\ {\isasymturnstile}\ \isabound{x}\ \isactrlbold N{\isasymrbrakk}\ {\isasymLongrightarrow}\ \isabound{{\isasymDelta}}\ {\isasymturnstile}\ \isavar{R{\isacharprime}{\kern0pt}}\ \isactrlbold {\isasymcdot}\ \isabound{y}\ \isactrlbold {\isasymcdot}\ \isabound{x}\ \isactrlbold B{\isacharsemicolon}{\kern0pt}\ {\isasymAnd}\isabound{{\isasymDelta}}\ \isabound{y}\ \isabound{x}{\isachardot}{\kern0pt}\ {\isasymlbrakk}\isabound{{\isasymDelta}}\ {\isasymturnstile}\ \isabound{y}\ \isactrlbold N{\isacharsemicolon}{\kern0pt}\ \isabound{{\isasymDelta}}\ {\isasymturnstile}\ \isabound{x}\ \isactrlbold N{\isacharsemicolon}{\kern0pt}\ \isabound{{\isasymDelta}}\ {\isasymturnstile}\ \isavar{R{\isacharprime}{\kern0pt}}\ \isactrlbold {\isasymcdot}\ \isabound{y}\ \isactrlbold {\isasymcdot}\ \isabound{x}{\isasymrbrakk}\ {\isasymLongrightarrow}\ \isabound{{\isasymDelta}}\ {\isasymturnstile}\ \isavar{R}\ \isactrlbold {\isasymcdot}\ {\isacharparenleft}{\kern0pt}\isavar{F}\ \isactrlbold {\isasymcdot}\ \isabound{y}{\isacharparenright}{\kern0pt}\ \isactrlbold {\isasymcdot}\ {\isacharparenleft}{\kern0pt}\isavar{F}\ \isactrlbold {\isasymcdot}\ \isabound{x}{\isacharparenright}{\kern0pt}{\isacharsemicolon}{\kern0pt}\ \isavar{{\isasymGamma}}\ {\isasymturnstile}\ \isaconst{rga{\isachardot}{\kern0pt}trmWF}\ \isaconst{rga{\isachardot}{\kern0pt}trmNatD}\ \isavar{R}{\isasymrbrakk}\ {\isasymLongrightarrow}\ \isavar{{\isasymGamma}}\ {\isasymturnstile}\ \isaconst{rga{\isachardot}{\kern0pt}trmWF}\ \isaconst{rga{\isachardot}{\kern0pt}trmNatD}\ \isavar{R{\isacharprime}{\kern0pt}}}%
}%
\SNIP{SIGA-Paper-Statements:context:sgb-ex+4-0}{%
\isakeywordONE{context}\isamarkupfalse%
\ sgb{\isacharunderscore}{\kern0pt}ex%
}%
\SNIP{SIGA-Paper-Statements:thm:sgbb-WF-ot1-0}{%
\isakeywordONE{thm}\isamarkupfalse%
\ sgbb{\isacharunderscore}{\kern0pt}WF{\isacharunderscore}{\kern0pt}ot{\isadigit{1}}%
\isanewline%
}%
\SNIP{SIGA-Paper-Statements:thm:sgbb-WF-ot1-1}{%
\isa{{\isasymemptyset}\ {\isasymturnstile}\ \isaconst{trmWF}\ \isaconst{trmNatD}\ {\isacharparenleft}{\kern0pt}\isaconst{oOpCK}\ {\isadigit{1}}{\isacharparenright}{\kern0pt}}%
}%
\SNIP{SIGA-Paper-Statements:thm:sgb-B87-lit1-0}{%
\isakeywordONE{thm}\isamarkupfalse%
\ sgb{\isacharunderscore}{\kern0pt}B{\isadigit{8}}{\isadigit{7}}{\isacharunderscore}{\kern0pt}lit{\isadigit{1}}%
\isanewline%
}%
\SNIP{SIGA-Paper-Statements:thm:sgb-B87-lit1-1}{%
\isa{{\isasymemptyset}\ {\isasymturnstile}\ \isaconst{sgcLit}\ {\isadigit{1}}}%
}%
\SNIP{SIGA-Paper-Statements:context:rga+88-0}{%
\isakeywordONE{context}\isamarkupfalse%
\ rga%
}%
\SNIP{SIGA-Paper-Statements:thm:sgb-T-WF-ot1-0}{%
\isakeywordONE{thm}\isamarkupfalse%
\ sgb{\isacharunderscore}{\kern0pt}T{\isacharunderscore}{\kern0pt}WF{\isacharunderscore}{\kern0pt}ot{\isadigit{1}}%
\isanewline%
}%
\SNIP{SIGA-Paper-Statements:thm:sgb-T-WF-ot1-1}{%
\isa{\isaconst{prf{\isacharunderscore}{\kern0pt}derives{\isachardot}{\kern0pt}entails}\ {\isacharparenleft}{\kern0pt}\isaconst{sri{\isacharunderscore}{\kern0pt}host{\isachardot}{\kern0pt}sri{\isacharunderscore}{\kern0pt}derives}\ {\isacharbraceleft}{\kern0pt}{\isadigit{1}}{\isadigit{0}}{\isacharcomma}{\kern0pt}\ {\isadigit{1}}{\isadigit{1}}{\isacharbraceright}{\kern0pt}\ \isaconst{sgb{\isacharunderscore}{\kern0pt}ar}\ \isaconst{sgb{\isacharunderscore}{\kern0pt}ante}\ {\isacharparenleft}{\kern0pt}\isaconst{sri{\isacharunderscore}{\kern0pt}tab{\isachardot}{\kern0pt}sgf{\isacharunderscore}{\kern0pt}gfix}\ {\isacharbraceleft}{\kern0pt}{\isadigit{1}}{\isadigit{0}}{\isacharcomma}{\kern0pt}\ {\isadigit{1}}{\isadigit{1}}{\isacharbraceright}{\kern0pt}\ \isaconst{sgb{\isacharunderscore}{\kern0pt}ar}{\isacharparenright}{\kern0pt}\ {\isacharparenleft}{\kern0pt}{\isasymlambda}{\isacharunderscore}{\kern0pt}\ {\isacharunderscore}{\kern0pt}{\isachardot}{\kern0pt}\ {\isacharbrackleft}{\kern0pt}{\isacharbrackright}{\kern0pt}{\isacharparenright}{\kern0pt}{\isacharparenright}{\kern0pt}\ {\isasymemptyset}\ {\isacharparenleft}{\kern0pt}\isaconst{trmWF}\ \isaconst{trmNatD}\ {\isacharparenleft}{\kern0pt}\isaconst{oOpCK}\ {\isadigit{1}}{\isacharparenright}{\kern0pt}{\isacharparenright}{\kern0pt}}%
}%
\SNIP{SIGA-Paper-Statements:thm:sgb-T-B87-lit1-0}{%
\isakeywordONE{thm}\isamarkupfalse%
\ sgb{\isacharunderscore}{\kern0pt}T{\isacharunderscore}{\kern0pt}B{\isadigit{8}}{\isadigit{7}}{\isacharunderscore}{\kern0pt}lit{\isadigit{1}}%
\isanewline%
}%
\SNIP{SIGA-Paper-Statements:thm:sgb-T-B87-lit1-1}{%
\isa{\isaconst{prf{\isacharunderscore}{\kern0pt}derives{\isachardot}{\kern0pt}entails}\ {\isacharparenleft}{\kern0pt}\isaconst{sri{\isacharunderscore}{\kern0pt}host{\isachardot}{\kern0pt}sri{\isacharunderscore}{\kern0pt}derives}\ {\isacharbraceleft}{\kern0pt}{\isadigit{1}}{\isadigit{0}}{\isacharcomma}{\kern0pt}\ {\isadigit{1}}{\isadigit{1}}{\isacharbraceright}{\kern0pt}\ \isaconst{sgb{\isacharunderscore}{\kern0pt}ar}\ \isaconst{sgb{\isacharunderscore}{\kern0pt}ante}\ {\isacharparenleft}{\kern0pt}\isaconst{sri{\isacharunderscore}{\kern0pt}tab{\isachardot}{\kern0pt}sgf{\isacharunderscore}{\kern0pt}gfix}\ {\isacharbraceleft}{\kern0pt}{\isadigit{1}}{\isadigit{0}}{\isacharcomma}{\kern0pt}\ {\isadigit{1}}{\isadigit{1}}{\isacharbraceright}{\kern0pt}\ \isaconst{sgb{\isacharunderscore}{\kern0pt}ar}{\isacharparenright}{\kern0pt}\ {\isacharparenleft}{\kern0pt}{\isasymlambda}{\isacharunderscore}{\kern0pt}\ {\isacharunderscore}{\kern0pt}{\isachardot}{\kern0pt}\ {\isacharbrackleft}{\kern0pt}{\isacharbrackright}{\kern0pt}{\isacharparenright}{\kern0pt}{\isacharparenright}{\kern0pt}\ {\isasymemptyset}\ {\isacharparenleft}{\kern0pt}\isaconst{sgcLit}\ {\isadigit{1}}{\isacharparenright}{\kern0pt}}%
}%
\SNIP{SIGA-Paper-Statements:context:sri-tab+13-0}{%
\isakeywordONE{context}\isamarkupfalse%
\ sri{\isacharunderscore}{\kern0pt}tab%
}%
\SNIP{SIGA-Paper-Statements:thm:sgfR-pos-ri+1-0}{%
\isakeywordONE{thm}\isamarkupfalse%
\ sgfR{\isacharunderscore}{\kern0pt}pos{\isacharunderscore}{\kern0pt}ri%
\isanewline%
}%
\SNIP{SIGA-Paper-Statements:thm:sgfR-pos-ri+1-1}{%
\isa{{\isasymlbrakk}\isaconst{sri{\isacharunderscore}{\kern0pt}tab}\ \isavar{slt}\ \isavar{sR}\ \isavar{E}\ \isavar{ar}\ \isavar{lv}\ \isavar{ante}{\isacharsemicolon}{\kern0pt}\ \isavar{k{\isadigit{0}}{\isachardot}{\kern0pt}{\isadigit{0}}}\ {\isasymin}\ \isavar{E}{\isacharsemicolon}{\kern0pt}\ \isaconst{length}\ \isavar{ts}\ {\isacharequal}{\kern0pt}\ \isavar{ar}\ \isavar{k{\isadigit{0}}{\isachardot}{\kern0pt}{\isadigit{0}}}{\isacharsemicolon}{\kern0pt}\ \isaconst{sri{\isacharunderscore}{\kern0pt}tab{\isachardot}{\kern0pt}sgfR{\isacharunderscore}{\kern0pt}pos}\ \isavar{E}\ \isavar{ar}\ \isavar{k}\ \isavar{b}{\isasymrbrakk}\ {\isasymLongrightarrow}\ \isaconst{sri{\isacharunderscore}{\kern0pt}tab{\isachardot}{\kern0pt}sgfR{\isacharunderscore}{\kern0pt}pos}\ \isavar{E}\ \isavar{ar}\ \isavar{k}\ {\isacharparenleft}{\kern0pt}\isaconst{sri{\isacharunderscore}{\kern0pt}F}\ \isavar{k{\isadigit{0}}{\isachardot}{\kern0pt}{\isadigit{0}}}\ \isavar{ts}\ \isavar{b}{\isacharparenright}{\kern0pt}}%
}%
\SNIP{SIGA-Paper-Statements:thm:sgfR-of-sgf+1-0}{%
\isakeywordONE{thm}\isamarkupfalse%
\ sgfR{\isacharunderscore}{\kern0pt}of{\isacharunderscore}{\kern0pt}sgf%
\isanewline%
}%
\SNIP{SIGA-Paper-Statements:thm:sgfR-of-sgf+1-1}{%
\isa{{\isasymlbrakk}\isaconst{sri{\isacharunderscore}{\kern0pt}tab}\ \isavar{slt}\ \isavar{sR}\ \isavar{E}\ \isavar{ar}\ \isavar{lv}\ \isavar{ante}{\isacharsemicolon}{\kern0pt}\ \isaconst{sri{\isacharunderscore}{\kern0pt}tab{\isachardot}{\kern0pt}sgf{\isacharunderscore}{\kern0pt}pos}\ \isavar{E}\ \isavar{ar}\ \isavar{k}\ \isavar{t}{\isasymrbrakk}\ {\isasymLongrightarrow}\ \isaconst{sri{\isacharunderscore}{\kern0pt}tab{\isachardot}{\kern0pt}sgfR{\isacharunderscore}{\kern0pt}pos}\ \isavar{E}\ \isavar{ar}\ \isavar{k}\ \isavar{t}\isasep\isanewline
}%
\SNIP{SIGA-Paper-Statements:thm:sgfR-of-sgf+1-2}{%
{\isasymlbrakk}\isaconst{sri{\isacharunderscore}{\kern0pt}tab}\ \isavar{slt}\ \isavar{sR}\ \isavar{E}\ \isavar{ar}\ \isavar{lv}\ \isavar{ante}{\isacharsemicolon}{\kern0pt}\ \isaconst{sri{\isacharunderscore}{\kern0pt}tab{\isachardot}{\kern0pt}sgf{\isacharunderscore}{\kern0pt}neg}\ \isavar{E}\ \isavar{ar}\ \isavar{k}\ \isavar{t}{\isasymrbrakk}\ {\isasymLongrightarrow}\ \isaconst{sri{\isacharunderscore}{\kern0pt}tab{\isachardot}{\kern0pt}sgfR{\isacharunderscore}{\kern0pt}neg}\ \isavar{E}\ \isavar{ar}\ \isavar{k}\ \isavar{t}}%
}%
\SNIP{SIGA-Paper-Statements:thm:sgfR-of-gfix+1-0}{%
\isakeywordONE{thm}\isamarkupfalse%
\ sgfR{\isacharunderscore}{\kern0pt}of{\isacharunderscore}{\kern0pt}gfix%
\isanewline%
}%
\SNIP{SIGA-Paper-Statements:thm:sgfR-of-gfix+1-1}{%
\isa{{\isasymlbrakk}\isaconst{sri{\isacharunderscore}{\kern0pt}tab}\ \isavar{slt}\ \isavar{sR}\ \isavar{E}\ \isavar{ar}\ \isavar{lv}\ \isavar{ante}{\isacharsemicolon}{\kern0pt}\ \isaconst{sri{\isacharunderscore}{\kern0pt}tab{\isachardot}{\kern0pt}sgf{\isacharunderscore}{\kern0pt}gfix}\ \isavar{E}\ \isavar{ar}\ \isavar{P}\ \isavar{{\isasymGamma}}\ \isavar{c}{\isasymrbrakk}\ {\isasymLongrightarrow}\ \isaconst{sri{\isacharunderscore}{\kern0pt}tab{\isachardot}{\kern0pt}sgfR{\isacharunderscore}{\kern0pt}gfix}\ \isavar{E}\ \isavar{ar}\ \isavar{P}\ \isavar{{\isasymGamma}}\ \isavar{c}}%
}%
\SNIP{SIGA-Paper-Statements:context:sri-host0+8-0}{%
\isakeywordONE{context}\isamarkupfalse%
\ sri{\isacharunderscore}{\kern0pt}host{\isadigit{0}}%
}%
\SNIP{SIGA-Paper-Statements:thm:sgfr-contra-gen+1-0}{%
\isakeywordONE{thm}\isamarkupfalse%
\ sgfr{\isacharunderscore}{\kern0pt}contra{\isacharunderscore}{\kern0pt}gen%
\isanewline%
}%
\SNIP{SIGA-Paper-Statements:thm:sgfr-contra-gen+1-1}{%
\isa{{\isasymlbrakk}\isaconst{sri{\isacharunderscore}{\kern0pt}host{\isadigit{0}}}\ \isavar{slt}\ \isavar{sR}\ \isavar{E}\ \isavar{ar}\ \isavar{lv}\ \isavar{ante}\ \isavar{X}{\isacharsemicolon}{\kern0pt}\ {\isasymAnd}\isabound{P}\ \isabound{{\isasymGamma}}\ \isabound{c}{\isachardot}{\kern0pt}\ \isaconst{sri{\isacharunderscore}{\kern0pt}tab{\isachardot}{\kern0pt}sgfR{\isacharunderscore}{\kern0pt}gfix}\ \isavar{E}\ \isavar{ar}\ \isabound{P}\ \isabound{{\isasymGamma}}\ \isabound{c}\ {\isasymLongrightarrow}\ \isavar{X}\ \isabound{P}\ \isabound{{\isasymGamma}}\ \isabound{c}{\isacharsemicolon}{\kern0pt}\ {\isadigit{1}}{\isadigit{0}}\ {\isasymin}\ \isavar{E}{\isacharsemicolon}{\kern0pt}\ \isavar{ar}\ {\isadigit{1}}{\isadigit{0}}\ {\isacharequal}{\kern0pt}\ {\isadigit{1}}{\isacharsemicolon}{\kern0pt}\ {\isasymAnd}\isabound{t}{\isachardot}{\kern0pt}\ \isavar{ante}\ {\isadigit{1}}{\isadigit{0}}\ {\isacharbrackleft}{\kern0pt}\isabound{t}{\isacharbrackright}{\kern0pt}\ {\isacharequal}{\kern0pt}\ \isabound{t}{\isasymrbrakk}\ {\isasymLongrightarrow}\ \isaconst{prf{\isacharunderscore}{\kern0pt}derives{\isachardot}{\kern0pt}entails}\ {\isacharparenleft}{\kern0pt}\isaconst{sri{\isacharunderscore}{\kern0pt}host{\isachardot}{\kern0pt}sri{\isacharunderscore}{\kern0pt}derives}\ \isavar{E}\ \isavar{ar}\ \isavar{ante}\ \isavar{X}\ {\isacharparenleft}{\kern0pt}{\isasymlambda}{\isacharunderscore}{\kern0pt}\ {\isacharunderscore}{\kern0pt}{\isachardot}{\kern0pt}\ {\isacharbrackleft}{\kern0pt}{\isacharbrackright}{\kern0pt}{\isacharparenright}{\kern0pt}{\isacharparenright}{\kern0pt}\ {\isasymemptyset}\ {\isacharparenleft}{\kern0pt}\isactrlbold {\isadigit{0}}\ \isactrlbold {\isacharequal}{\kern0pt}\ \isactrlbold n{\isadigit{1}}{\isacharparenright}{\kern0pt}}%
}%
\SNIP{SIGA-Paper-Statements:thm:sgfr-N-of-neg+1-0}{%
\isakeywordONE{thm}\isamarkupfalse%
\ sgfr{\isacharunderscore}{\kern0pt}N{\isacharunderscore}{\kern0pt}of{\isacharunderscore}{\kern0pt}neg%
\isanewline%
}%
\SNIP{SIGA-Paper-Statements:thm:sgfr-N-of-neg+1-1}{%
\isa{{\isasymlbrakk}\isaconst{sri{\isacharunderscore}{\kern0pt}host{\isadigit{0}}}\ \isavar{slt}\ \isavar{sR}\ \isavar{E}\ \isavar{ar}\ \isavar{lv}\ \isavar{ante}\ \isavar{X}{\isacharsemicolon}{\kern0pt}\ \isaconst{prf{\isacharunderscore}{\kern0pt}derives{\isachardot}{\kern0pt}entails}\ {\isacharparenleft}{\kern0pt}\isaconst{sri{\isacharunderscore}{\kern0pt}host{\isachardot}{\kern0pt}sri{\isacharunderscore}{\kern0pt}derives}\ \isavar{E}\ \isavar{ar}\ \isavar{ante}\ \isavar{X}\ {\isacharparenleft}{\kern0pt}{\isasymlambda}{\isacharunderscore}{\kern0pt}\ {\isacharunderscore}{\kern0pt}{\isachardot}{\kern0pt}\ {\isacharbrackleft}{\kern0pt}{\isacharbrackright}{\kern0pt}{\isacharparenright}{\kern0pt}{\isacharparenright}{\kern0pt}\ \isavar{{\isasymGamma}}\ {\isacharparenleft}{\kern0pt}\isactrlbold {\isasymnot}\isavar{a}{\isacharparenright}{\kern0pt}{\isasymrbrakk}\ {\isasymLongrightarrow}\ \isaconst{prf{\isacharunderscore}{\kern0pt}derives{\isachardot}{\kern0pt}entails}\ {\isacharparenleft}{\kern0pt}\isaconst{sri{\isacharunderscore}{\kern0pt}host{\isachardot}{\kern0pt}sri{\isacharunderscore}{\kern0pt}derives}\ \isavar{E}\ \isavar{ar}\ \isavar{ante}\ \isavar{X}\ {\isacharparenleft}{\kern0pt}{\isasymlambda}{\isacharunderscore}{\kern0pt}\ {\isacharunderscore}{\kern0pt}{\isachardot}{\kern0pt}\ {\isacharbrackleft}{\kern0pt}{\isacharbrackright}{\kern0pt}{\isacharparenright}{\kern0pt}{\isacharparenright}{\kern0pt}\ \isavar{{\isasymGamma}}\ {\isacharparenleft}{\kern0pt}\isavar{a}\ \isactrlbold N{\isacharparenright}{\kern0pt}}%
}%
\SNIP{SIGA-Paper-Statements:context:c3-exG+5-0}{%
\isakeywordONE{context}\isamarkupfalse%
\ c{\isadigit{3}}{\isacharunderscore}{\kern0pt}exG%
}%
\SNIP{SIGA-Paper-Statements:thm:c3-Rfn+1-0}{%
\isakeywordONE{thm}\isamarkupfalse%
\ c{\isadigit{3}}{\isacharunderscore}{\kern0pt}Rfn%
\isanewline%
}%
\SNIP{SIGA-Paper-Statements:thm:c3-Rfn+1-1}{%
\isa{\isaconst{c{\isadigit{3}}{\isacharunderscore}{\kern0pt}exG}\ \isavar{slt}\ \isavar{sR}\ \isavar{E}\ \isavar{ar}\ \isavar{lv}\ \isavar{ante}\ \isavar{X}\ \isavar{kU}\ \isavar{kH}\ {\isasymLongrightarrow}\ \isaconst{prf{\isacharunderscore}{\kern0pt}derives{\isachardot}{\kern0pt}entails}\ {\isacharparenleft}{\kern0pt}\isaconst{sri{\isacharunderscore}{\kern0pt}host{\isachardot}{\kern0pt}sri{\isacharunderscore}{\kern0pt}derives}\ \isavar{E}\ \isavar{ar}\ \isavar{ante}\ \isavar{X}\ {\isacharparenleft}{\kern0pt}{\isasymlambda}{\isacharunderscore}{\kern0pt}\ {\isacharunderscore}{\kern0pt}{\isachardot}{\kern0pt}\ {\isacharbrackleft}{\kern0pt}{\isacharbrackright}{\kern0pt}{\isacharparenright}{\kern0pt}{\isacharparenright}{\kern0pt}\ {\isasymemptyset}\ \isaconst{c{\isadigit{3}}Rfn}}%
}%
\SNIP{SIGA-Paper-Statements:context:gcalc-gfix+4-0}{%
\isakeywordONE{context}\isamarkupfalse%
\ gcalc{\isacharunderscore}{\kern0pt}gfix%
}%
\SNIP{SIGA-Paper-Statements:thm:sgbb-g-WF-img+1-0}{%
\isakeywordONE{thm}\isamarkupfalse%
\ sgbb{\isacharunderscore}{\kern0pt}g{\isacharunderscore}{\kern0pt}WF{\isacharunderscore}{\kern0pt}img%
\isanewline%
}%
\SNIP{SIGA-Paper-Statements:thm:sgbb-g-WF-img+1-1}{%
\isa{{\isasymlbrakk}\isaconst{gcalc{\isacharunderscore}{\kern0pt}gfix}\ \isavar{ent}{\isacharsemicolon}{\kern0pt}\ \isaconst{wfc}\ \isavar{{\isasymGamma}}{\isacharsemicolon}{\kern0pt}\ \isaconst{Syntax{\isacharunderscore}{\kern0pt}Term{\isachardot}{\kern0pt}closed}\ \isavar{R}{\isacharsemicolon}{\kern0pt}\ \isaconst{wft}\ \isavar{R}{\isacharsemicolon}{\kern0pt}\ \isaconst{Syntax{\isacharunderscore}{\kern0pt}Term{\isachardot}{\kern0pt}closed}\ \isavar{R{\isacharprime}{\kern0pt}}{\isacharsemicolon}{\kern0pt}\ \isaconst{wft}\ \isavar{R{\isacharprime}{\kern0pt}}{\isacharsemicolon}{\kern0pt}\ \isaconst{Syntax{\isacharunderscore}{\kern0pt}Term{\isachardot}{\kern0pt}closed}\ \isavar{F}{\isacharsemicolon}{\kern0pt}\ \isaconst{wft}\ \isavar{F}{\isacharsemicolon}{\kern0pt}\ {\isasymAnd}\isabound{{\isasymDelta}}\ \isabound{y}{\isachardot}{\kern0pt}\ \isavar{ent}\ \isabound{{\isasymDelta}}\ {\isacharparenleft}{\kern0pt}\isabound{y}\ \isactrlbold N{\isacharparenright}{\kern0pt}\ {\isasymLongrightarrow}\ \isavar{ent}\ \isabound{{\isasymDelta}}\ {\isacharparenleft}{\kern0pt}\isavar{F}\ \isactrlbold {\isasymcdot}\ \isabound{y}\ \isactrlbold N{\isacharparenright}{\kern0pt}{\isacharsemicolon}{\kern0pt}\ {\isasymAnd}\isabound{{\isasymDelta}}\ \isabound{y}\ \isabound{x}{\isachardot}{\kern0pt}\ {\isasymlbrakk}\isavar{ent}\ \isabound{{\isasymDelta}}\ {\isacharparenleft}{\kern0pt}\isabound{y}\ \isactrlbold N{\isacharparenright}{\kern0pt}{\isacharsemicolon}{\kern0pt}\ \isavar{ent}\ \isabound{{\isasymDelta}}\ {\isacharparenleft}{\kern0pt}\isabound{x}\ \isactrlbold N{\isacharparenright}{\kern0pt}{\isasymrbrakk}\ {\isasymLongrightarrow}\ \isavar{ent}\ \isabound{{\isasymDelta}}\ {\isacharparenleft}{\kern0pt}\isavar{R{\isacharprime}{\kern0pt}}\ \isactrlbold {\isasymcdot}\ \isabound{y}\ \isactrlbold {\isasymcdot}\ \isabound{x}\ \isactrlbold B{\isacharparenright}{\kern0pt}{\isacharsemicolon}{\kern0pt}\ {\isasymAnd}\isabound{{\isasymDelta}}\ \isabound{y}\ \isabound{x}{\isachardot}{\kern0pt}\ {\isasymlbrakk}\isavar{ent}\ \isabound{{\isasymDelta}}\ {\isacharparenleft}{\kern0pt}\isabound{y}\ \isactrlbold N{\isacharparenright}{\kern0pt}{\isacharsemicolon}{\kern0pt}\ \isavar{ent}\ \isabound{{\isasymDelta}}\ {\isacharparenleft}{\kern0pt}\isabound{x}\ \isactrlbold N{\isacharparenright}{\kern0pt}{\isacharsemicolon}{\kern0pt}\ \isavar{ent}\ \isabound{{\isasymDelta}}\ {\isacharparenleft}{\kern0pt}\isavar{R{\isacharprime}{\kern0pt}}\ \isactrlbold {\isasymcdot}\ \isabound{y}\ \isactrlbold {\isasymcdot}\ \isabound{x}{\isacharparenright}{\kern0pt}{\isasymrbrakk}\ {\isasymLongrightarrow}\ \isavar{ent}\ \isabound{{\isasymDelta}}\ {\isacharparenleft}{\kern0pt}\isavar{R}\ \isactrlbold {\isasymcdot}\ {\isacharparenleft}{\kern0pt}\isavar{F}\ \isactrlbold {\isasymcdot}\ \isabound{y}{\isacharparenright}{\kern0pt}\ \isactrlbold {\isasymcdot}\ {\isacharparenleft}{\kern0pt}\isavar{F}\ \isactrlbold {\isasymcdot}\ \isabound{x}{\isacharparenright}{\kern0pt}{\isacharparenright}{\kern0pt}{\isacharsemicolon}{\kern0pt}\ \isavar{ent}\ \isavar{{\isasymGamma}}\ {\isacharparenleft}{\kern0pt}\isaconst{rga{\isachardot}{\kern0pt}trmWF}\ \isaconst{rga{\isachardot}{\kern0pt}trmNatD}\ \isavar{R}{\isacharparenright}{\kern0pt}{\isasymrbrakk}\ {\isasymLongrightarrow}\ \isavar{ent}\ \isavar{{\isasymGamma}}\ {\isacharparenleft}{\kern0pt}\isaconst{rga{\isachardot}{\kern0pt}trmWF}\ \isaconst{rga{\isachardot}{\kern0pt}trmNatD}\ \isavar{R{\isacharprime}{\kern0pt}}{\isacharparenright}{\kern0pt}}%
}%
\SNIP{SIGA-Paper-Statements:context:sgb-ex+5-0}{%
\isakeywordONE{context}\isamarkupfalse%
\ sgb{\isacharunderscore}{\kern0pt}ex%
}%
\SNIP{SIGA-Paper-Statements:thm:sgbb-WF-ot1+1-0}{%
\isakeywordONE{thm}\isamarkupfalse%
\ sgbb{\isacharunderscore}{\kern0pt}WF{\isacharunderscore}{\kern0pt}ot{\isadigit{1}}%
\isanewline%
}%
\SNIP{SIGA-Paper-Statements:thm:sgbb-WF-ot1+1-1}{%
\isa{\isaconst{sgb{\isacharunderscore}{\kern0pt}ex}\ \isavar{slt}\ \isavar{sR}\ \isavar{E}\ \isavar{ar}\ \isavar{lv}\ \isavar{ante}\ \isavar{kA}\ \isavar{kR}\ {\isasymLongrightarrow}\ \isaconst{prf{\isacharunderscore}{\kern0pt}derives{\isachardot}{\kern0pt}entails}\ {\isacharparenleft}{\kern0pt}\isaconst{sri{\isacharunderscore}{\kern0pt}host{\isachardot}{\kern0pt}sri{\isacharunderscore}{\kern0pt}derives}\ \isavar{E}\ \isavar{ar}\ \isavar{ante}\ {\isacharparenleft}{\kern0pt}\isaconst{sri{\isacharunderscore}{\kern0pt}tab{\isachardot}{\kern0pt}sgf{\isacharunderscore}{\kern0pt}gfix}\ \isavar{E}\ \isavar{ar}{\isacharparenright}{\kern0pt}\ {\isacharparenleft}{\kern0pt}{\isasymlambda}{\isacharunderscore}{\kern0pt}\ {\isacharunderscore}{\kern0pt}{\isachardot}{\kern0pt}\ {\isacharbrackleft}{\kern0pt}{\isacharbrackright}{\kern0pt}{\isacharparenright}{\kern0pt}{\isacharparenright}{\kern0pt}\ {\isasymemptyset}\ {\isacharparenleft}{\kern0pt}\isaconst{trmWF}\ \isaconst{trmNatD}\ {\isacharparenleft}{\kern0pt}\isaconst{oOpCK}\ {\isadigit{1}}{\isacharparenright}{\kern0pt}{\isacharparenright}{\kern0pt}}%
}%
\SNIP{SIGA-Paper-Statements:thm:sgb-B87-lit1+1-0}{%
\isakeywordONE{thm}\isamarkupfalse%
\ sgb{\isacharunderscore}{\kern0pt}B{\isadigit{8}}{\isadigit{7}}{\isacharunderscore}{\kern0pt}lit{\isadigit{1}}%
\isanewline%
}%
\SNIP{SIGA-Paper-Statements:thm:sgb-B87-lit1+1-1}{%
\isa{\isaconst{sgb{\isacharunderscore}{\kern0pt}ex}\ \isavar{slt}\ \isavar{sR}\ \isavar{E}\ \isavar{ar}\ \isavar{lv}\ \isavar{ante}\ \isavar{kA}\ \isavar{kR}\ {\isasymLongrightarrow}\ \isaconst{prf{\isacharunderscore}{\kern0pt}derives{\isachardot}{\kern0pt}entails}\ {\isacharparenleft}{\kern0pt}\isaconst{sri{\isacharunderscore}{\kern0pt}host{\isachardot}{\kern0pt}sri{\isacharunderscore}{\kern0pt}derives}\ \isavar{E}\ \isavar{ar}\ \isavar{ante}\ {\isacharparenleft}{\kern0pt}\isaconst{sri{\isacharunderscore}{\kern0pt}tab{\isachardot}{\kern0pt}sgf{\isacharunderscore}{\kern0pt}gfix}\ \isavar{E}\ \isavar{ar}{\isacharparenright}{\kern0pt}\ {\isacharparenleft}{\kern0pt}{\isasymlambda}{\isacharunderscore}{\kern0pt}\ {\isacharunderscore}{\kern0pt}{\isachardot}{\kern0pt}\ {\isacharbrackleft}{\kern0pt}{\isacharbrackright}{\kern0pt}{\isacharparenright}{\kern0pt}{\isacharparenright}{\kern0pt}\ {\isasymemptyset}\ {\isacharparenleft}{\kern0pt}\isaconst{sgcLit}\ {\isadigit{1}}{\isacharparenright}{\kern0pt}}%
}%
}{}

\newcommand{\GetSnip}[1]{%
    \ifcsname snippet--#1\endcsname%
        \csname snippet--#1\endcsname%
    \else%
        \PackageWarning{snips}{Snippet ``#1'' is undefined.}%
        \emph{Warning: Snippet ``#1'' is undefined.}%
    \fi%
}

\newcommand{\Snippet}[1]{{%
  \newcount\i
  \i=0
  \loop
    \GetSnip{#1-\the\i}%
    \advance \i 1
  \ifcsname snippet--#1-\the\i\endcsname
  \repeat
}}

\newcommand{\SnippetPart}[3]{{%
  \newcount\i
  \i=#1
  \loop
    \ifnum \i=#2
      \renewcommand{\isanewline}{}%
    \fi
    \GetSnip{#3-\the\i}%
    \advance \i 1
    \ifnum \i>#2 {}
    \else \repeat
}}

\hypersetup{breaklinks=true}

\newcommand{\com}[1]{}

\long\def\note#1{}	%

\newcommand{\rga}{RGA\xspace}		%

\com{	%

}%

\makeatletter
\newlength{\doublefracgap}
\DeclareRobustCommand{\doublefrac}[2]{%
  \mathinner{\mathpalette\doublefrac@{{#1}{#2}}}%
}
\newcommand{\doublefrac@}[2]{\doublefrac@@#1#2}
\newcommand{\doublefrac@@}[3]{%
  \ooalign{%
    \raisebox{\doublefracgap}{$\m@th#1\frac{#2}{\phantom{#3}}$}\cr
    \raisebox{-\doublefracgap}{$\m@th#1\frac{\phantom{#2}}{#3}$}\cr
  }%
}
\newcommand{\ddoublefrac}[2]{{\displaystyle\doublefrac{#1}{#2}}}

\makeatother

\newcommand{\irl}[1]{\ensuremath{\mathit{#1}}}		%

\newcommand{\infrule}[3][]{\cfrac{#2}{#3}\IfStrEq{#1}{}{}{\ \irl{#1}}}
\newcommand{\infeqv}[3][]{\ddoublefrac{#2}{#3}\IfStrEq{#1}{}{}{\ \irl{#1}}}
\newcommand{\infceqv}[4][]{\cfrac{#2\qquad}{}\ddoublefrac{#3}{#4}
				\IfStrEq{#1}{}{}{\ \irl{#1}}}

\newtheorem{thm}{Theorem}[section]
\newtheorem{cor}[thm]{Corollary}
\newtheorem{lem}[thm]{Lemma}
\newtheorem{prop}[thm]{Proposition}
\newtheorem{defi}[thm]{Definition}
\theoremstyle{definition}
\newtheorem{rem}[thm]{Remark}

\theoremstyle{plain}
\makeatletter
\@for\siga@env:=thm,cor,lem,prop,defi,rem,exa\do{%
  \expandafter\gdef\csname theH\siga@env\endcsname{\thesection.\arabic{thm}}}
\makeatother

\crefname{thm}{Theorem}{Theorems}
\crefname{cor}{Corollary}{Corollaries}
\crefname{lem}{Lemma}{Lemmas}
\crefname{prop}{Proposition}{Propositions}
\crefname{defi}{Definition}{Definitions}
\crefname{rem}{Remark}{Remarks}
\crefname{exa}{Example}{Examples}

\providecommand{\rga}{RGA\xspace}
\providecommand{\iga}{IGA\xspace}
\newcommand{\artifacttag}{\texttt{siga-}\allowbreak\texttt{2026-12-21}\xspace}	%
\newcommand{\cA}{\mathcal A}             %
\newcommand{\fix}{\mathrm{fix}}          %
\newcommand{\Acc}{\mathrm{Acc}}          %
\newcommand{\WF}{\mathrm{WF}}            %
\newcommand{\Tr}{\mathrm{Tr}}            %
\newcommand{\ent}{\vdash}
\newcommand{\NN}{\,\mathbf N}            %
\newcommand{\BB}{\,\mathbf B}            %
\providecommand{\isnus}{\textunderscore\penalty3000\hskip0pt\relax}
\newcommand{\isn}[1]{\textsf{\begingroup\let\_\isnus#1\endgroup}}   %
\newcount\ssnipcnt
\newcommand{\ssnipbody}[1]{%
  \ssnipcnt=1
  \loop
    \GetSnip{#1-\the\ssnipcnt}%
    \advance\ssnipcnt 1
  \ifcsname snippet--#1-\the\ssnipcnt\endcsname
  \repeat}
\newcommand{\isastmtof}[2]{%
  \par\addvspace{\medskipamount}
  {\small\begin{isabellebody}\raggedright\noindent
  \textsf{#2}:\ \ssnipbody{#1}%
  \par\end{isabellebody}}\addvspace{\medskipamount}}
\newcommand{\ssniplabel}[1]{%
  \IfSubStr{#1}{+}{\StrBefore{#1}{+}[\ssnipbase]}{\def\ssnipbase{#1}}%
  \StrSubstitute{\ssnipbase}{-}{\_}}
\newcommand{\isastmt}[1]{\isastmtof{SIGA-Paper-Statements:thm:#1}{\ssniplabel{#1}}}
\newcommand{\isastmtLoc}[1]{\isastmtof{SIGA-Paper-Statements:thm:#1}{\ssniplabel{#1}\textrm{, exported form}}}
\newcommand{\isaline}[2]{%
  \par\smallskip\noindent
  {\renewcommand{\SNIP}[2]{\expandafter\gdef\csname snippet--##1\endcsname{##2}}%
  \setbox0\hbox{\GetSnip{SIGA-Paper-Statements:thm:#1-1}}}%
  {\small\begin{isabellebody}\raggedright\noindent
  \textsf{\ssniplabel{#1}} (#2):\ \GetSnip{SIGA-Paper-Statements:thm:#1-#2}%
  \par\end{isabellebody}}\smallskip}
\newcommand{\vp}[1]{\textup{\textsc{[#1]}}\enspace}
\newcommand{\lab}[1]{\textsc{[#1]}}
\newcommand{\pfidea}[1][]{\par\smallskip\noindent\textit{Proof idea#1.}\enspace}
\newcommand{\pfsketch}[1][]{\par\smallskip\noindent\textit{Proof sketch#1.}\enspace}
\newcommand{\kc}[1]{\mathsf{#1}}                         %
\newcommand{\ri}[3]{#1[#2]\,{\Rightarrow}\,#3}            %
\newcommand{\ante}{\mathrm{ante}}                        %
\newcommand{\ar}{\mathrm{ar}}                            %
\newcommand{\lv}{\mathrm{rk}}                            %
\newcommand{\hst}[1]{\vdash_{#1}}                        %
\newcommand{\hstb}[2]{\vdash_{#1}^{#2}}                  %
\newcommand{\nhst}[1]{\nvdash_{#1}}
\newcommand{\nhstb}[2]{\nvdash_{#1}^{#2}}
\newcommand{\hstr}[1]{\vdash_{#1}^{\mathrm r}}           %
\newcommand{\hstrb}[2]{\vdash_{#1}^{\mathrm r,#2}}       %
\newcommand{\igad}{\vdash_{\mathrm{IGA}}}                %
\newcommand{\nigad}{\nvdash_{\mathrm{IGA}}}
\newcommand{\rgad}{\vdash_{\mathrm{RGA}}}                %
\newcommand{\Tpd}{T_{\kc{pd}}}                           %
\newcommand{\Tv}{T_{\kc V}}                              %
\newcommand{\Tbh}{T_{\kc{BH}}}                           %
\newcommand{\srcd}[1]{\vdash^{\mathrm{acc}}_{#1}}           %
\newcommand{\trs}[1]{{#1}^{\ast}}                           %
\newcommand{\trsw}[1]{(#1)^{W}}                             %
\newcommand{\WS}[1]{W^{S}_{#1}}                             %
\newcommand{\rdg}[1]{{#1}^{\circ}}                          %
\newcommand{\Tu}{T_{\mathrm{univ}}}                            %
\newcommand{\Tl}{T_{\kc L}}                              %
\newcommand{\Tq}{T_{\kc Q}}                              %
\newcommand{\Ttr}{T_{\kc{Tr}}}                           %
\newcommand{\Tlv}{T_{\kc{lv}}}                           %
\newcommand{\Tc}{T_{\kc C}}                              %
\newcommand{\Tcq}{T_{\kc C}^{\kc Q}}                     %
\newcommand{\Tn}[1]{T_{#1}}                              %
\newcommand{\Ba}[1]{B_{#1}}                              %
\newcommand{\Wri}[1]{W_{#1}}                             %
\newcommand{\ltv}{\prec_{\kc V}}                         %
\newcommand{\ltbh}{\prec_{\kc{BH}}}                      %
\newcommand{\ltk}[1]{\prec_{\mathrm{OT}(#1)}}             %
\newcommand{\ltw}{\prec_{\mathrm{OT}(\omega)}}            %
\newcommand{\ltq}{\prec_{\kc Q}}                         %
\newcommand{\ltn}{<_{\mathbb N}}                         %
\newcommand{\ConIGA}{\mathit{Con}_{\mathrm{IGA}}}        %
\newcommand{\Sn}[1]{\mathit{Con}_{T_{#1}}}                  %
\newcommand{\Tin}{\mathit{In}}                            %
\newcommand{\Tout}{\mathit{Out}}                          %
\newcommand{\Lev}{\mathcal{L}}                            %
\newcommand{\LevT}{\mathcal{T}}                           %
\newcommand{\gdj}[4]{#1;\,#2 \Vdash_{#3} #4}               %
\newcommand{\Cona}[1]{\mathit{Con}^{\kc{lv}}_{#1}}       %
\newcommand{\ltc}{\prec_{\mathrm{CNF}}}                   %
\newcommand{\ltcr}{\sqsubset}                            %
\newcommand{\Tlc}{T_{\kc{lc}}}                           %
\newcommand{\Bc}[1]{B^{\kc{lc}}_{#1}}                   %
\newcommand{\Conc}[1]{\mathit{Con}^{\kc{lc}}_{#1}}       %
\newcommand{\cdn}[1]{\mathrm{code}(#1)}                 %
\newcommand{\cln}[2]{\mathrm{cl}(#1, #2)}                 %
\newcommand{\clp}[2]{#1\mathbin{@}#2}                    %
\newcommand{\Setz}{\mathrm{Set}_0}                       %
\newcommand{\cset}{s_0}                                  %
\newcommand{\Vl}[1]{\mathcal{V}_{#1}}                     %
\newcommand{\dotminus}{\mathbin{\dot{-}}}
\newcommand{\Hlt}[1]{\mathit{NH}_{#1}}                   %

\title{Strict Rule-Implication over Grounded Arithmetic}
\author{Bryan Ford\\EPFL}
\date{}					%

\begin{document}
\maketitle

\begin{abstract}
Grounded arithmetic allows conditional proof only from a provably
decided hypothesis; without that restriction, conditional proof
yields Curry's paradox.  This paper adds to Inductive Grounded
Arithmetic (\iga) one
formula former, a \emph{strict rule-implication}
$\ri{\kc k}{\vec t}{b}$: ``from the antecedent that a fixed table
assigns to $\kc k$ at the arguments $\vec t$, conclude $b$''.  It is
introduced by conditional proof from that antecedent, at arguments
that are provably numbers, and eliminated by modus ponens.  A table
meets two conditions: a guard on self-mention, and accessibility
along the guard's order.

At every table over a valued order package (orders computed by terms
of the system), the system, the \emph{host}, is sound and
complete for an evaluation whose certificates are its own proofs,
hence consistent; with primitive recursive coders for the table it is
proof-grounded, with decidable proof checking.  At the empty table
the host
is \iga.  At named tables it derives sentences that \iga
does not: well-foundedness of orders of ordinal notations, \iga's consistency sentence, and a reflection sentence for
\iga.  In a family of tables
$\Tn 0, \Tn 1, \ldots$, the host at $\Tn{n+1}$ derives the
consistency sentence of the checker of the host at $\Tn n$, which
that host does not derive; one table with a level argument shows the
same pattern under a bound on the introduction rule, also with the
bounds taken along the order of Cantor normal form codes.  At a table whose antecedents are base-language formulas that \iga
decides, the host with \iga's own fixed-point grammar derives, at
well-formed contexts, exactly \iga's judgments of the base language.
For each hypothesis of the soundness theorem, a control shows the two
rules deriving $0=1$ where it alone fails; further controls do the
same for the proviso on arguments and for the restriction on slots in
the grammar of the fixed-point rule.  These results are
machine-checked in Isabelle/HOL.

These orders come from the proof-theoretic literature, a Veblen
notation for the ordinals below $\Gamma_0$ and Buchholz's system at
each finite level and over all finite levels, except the last, which
extends Buchholz's system at level $\omega$.  A host proves two
sentences that $\mathrm{ID}_\omega$ and
$(\Pi^1_1\text{-}\mathrm{CA})+\mathrm{BI}$ do not prove:
well-foundedness of that last order, and Buchholz's termination
sentence at $\omega$.  This non-provability rests on a machine-checked
proof of Buchholz's bound theorem and on short steps labeled cited or
argued; upper bounds on the hosts are predicted only.
\end{abstract}

\newpage
\setcounter{tocdepth}{2}
\tableofcontents
\newpage

\section{Introduction}
\label{sec:intro}

A proof assistant's user writes ``if $A$ then $B$'' without a second
thought.  In a grounded arithmetic the phrase is rationed.  A sentence
there is true only when a terminating computation makes it so, a
sentence that no computation settles has no truth value, and the
conditional $\neg A \vee B$ has a value only when enough of $A$ and
$B$ has one.  Reflective Grounded Arithmetic (\rga)~\cite{rga-paper}
and its extension by fixed-point induction, Inductive Grounded
Arithmetic (\iga)~\cite{iga-paper}, therefore have a deduction theorem
only at a decided hypothesis: from a derivation of $B$ under the
hypothesis $A$ one may conclude $\neg A \vee B$, for every $B$,
exactly when $A$ is provably decided~\cite{ford-conrga}.  The restriction is not an
oversight.  Conditional proof at an arbitrary hypothesis is Curry's
paradox~\cite{curry42inconsistency}, and the earlier paper on \iga
shows where the purchase of a classical conditional leads: one
bivalence rule per predicate (a rule that declares the predicate
decided), each a commitment with a semantic cost of its
own~\cite{iga-paper}: every such rule takes a soundness proof of its
own, and with the rule for the truth predicate the system is no
longer proof-grounded.  The present paper obtains four
well-foundedness sentences and \iga's consistency sentence, which the
\iga paper obtains from such rules or from an adopted claim, and one
further well-foundedness sentence, from one formula former and no
bivalence rule, in systems that stay sound and complete for an
evaluation whose certificates are the systems' own proofs.

Instead of a conditional at
every hypothesis, the system gets a conditional at the hypotheses
listed in a \emph{table}, fixed once as part of the system's
definition.  The smallest useful example has one entry.  Let
$\kc{pd}$ be a new constant with two argument places, called slots,
and let the table assign to $\kc{pd}$ at the slots $x, y$ the
antecedent ``$y$ is the predecessor of $x$'', the equation $S\,y = x$.
The new formula
\[
  \ri{\kc{pd}}{x, y}{b}
\]
is a \emph{rule-implication}: for any formula $b$, in which $x$ and
$y$ may occur, it packages the inference ``from $S\,y = x$, conclude
$b$'' as a formula.  It is introduced by
deriving $b$ under the hypothesis $S\,y = x$, provided $x$ and $y$
are provably numbers, and it is eliminated by modus ponens.  The
proviso on the slots is what the word \emph{strict} refers to.

An element is \emph{accessible} along a relation when everything
below it in the relation is accessible.  This is an inductive
definition: an element with nothing below it is accessible, then the
elements that have only such elements below them, and so on, so that
no infinite descent starts at an accessible element.  A relation is
well-founded when every element is accessible.  Along the predecessor
relation every natural number is accessible, $0$ because it has no
predecessor and $S\,n$ because $n$ is.  With the rule-implication,
accessibility along the predecessor relation is one recursive
definition,
\[
  \Wri{\kc{pd}}(x) \;\equiv\; \forall y.\ \ri{\kc{pd}}{x, y}{\Wri{\kc{pd}}(y)},
\]
``$x$ is accessible when every $y$ that the antecedent makes a
predecessor of $x$ is accessible'', and \iga's fixed-point induction,
extended by one clause that lets a rule-implication occur in such a
body, is its induction principle.  A reader who knows type theory
will recognize the accessibility predicate of well-founded
recursion, $\mathrm{Acc}(x)$ with the one constructor
$(\forall y.\ R\,y\,x \to \mathrm{Acc}(y)) \to \mathrm{Acc}(x)$%
~\cite{nordstrom88terminating,bove05modelling}, with a table
constant in the place of the relation $R$.  The analogy has a limit:
the arrow of the type theory accepts every hypothesis, and the
rule-implication only the antecedent that the table assigns.  This
example, the predecessor table, recurs throughout the paper.

\paragraph{The idea in two lines.}
The effect of the rule-implication shows where \iga's proofs get
stuck: at an induction whose motive is a conditional with an
accessibility atom as its hypothesis.  The \iga paper derives
the well-foundedness sentence of the Veblen notation order $\ltv$ in
\iga extended by one rule, bivalence of the accessibility atom
$\Acc_{\ltv}$.  That derivation uses the rule at a single place, to
obtain a motive that says ``for every accessible $e$,
$\mathrm{RC}(c,e)$''.  Here $c$ and $e$ are codes of Veblen terms,
and $\mathrm{RC}(c,e)$ says that every valid code of the term
$\varphi(c,e)$, with $\varphi$ the two-argument Veblen function, is
accessible along $\ltv$; \S\ref{sec:veblen} explains the role of
this property in the derivation.  The extended \iga writes the motive as a
disjunction.  The host of this paper writes the same motive with a
rule-implication at a constant $\kc V$ whose antecedent the table
sets to $\Acc_{\ltv}(e)$:
\begin{align*}
  \text{\iga with bivalence of $\Acc_{\ltv}$:}\quad
     & \forall e.\ \neg\Acc_{\ltv}(e) \,\vee\, \mathrm{RC}(c,e)\\
  \text{the host at the table of $\kc V$:}\quad
     & \forall e.\ \ri{\kc V}{e}{\mathrm{RC}(c,e)}
\end{align*}
Each line is established, at a fresh number $e$, from one and the
same hypothetical derivation of $\mathrm{RC}(c,e)$ under the
hypothesis $\Acc_{\ltv}(e)$.  The bivalence rule, a rule that \iga
does not have, turns that derivation into the first line.  The
introduction rule of the rule-implication turns the same derivation
into the second line, and modus ponens uses the second line where
disjunctive syllogism uses the first.

\paragraph{The question and the answer.}
What does a strict rule-implication over a table of constants give,
within proof-grounded systems, over \iga?  \emph{Proof-grounded} is
the series' term for a system that is sound and complete for an
evaluation whose certificates, at a universal claim, are the system's
own proofs~\cite{coind-paper,iga-paper}; for the hosts,
\S\ref{sec:pg} uses the form that also asks for decidable proofs
and makes the term precise.  The answer built here is one system
schema, the \emph{host}, the system that hosts a table: \rga, the
rule-implication over a table $T$, and \iga's fixed-point rule.  The paper writes $\Gamma \hst{T} \varphi$
when the host at $T$ derives $\varphi$ from the hypotheses $\Gamma$.

Five terms recur in the statements; the first four describe how a
table may refer to itself.  The antecedent of the predecessor table
mentions no table constant, but an antecedent may mention constants,
its own among them, and then something has to go down.  The first
slot of a constant is its \emph{level slot}, the argument along which
an antecedent may refer back to its own constant: the antecedent of a
constant at the level slot $u$ may mention the same constant only
where the level slot is below $u$ (\S\ref{sec:tables}).  Below in
which order is the business of the constant's \emph{rank}, a number
that the table assigns to each constant.  Constants of one rank
descend along one order, and an antecedent may mention constants of
lower rank without restriction.  The orders come as an \emph{order
package}: one order for each rank, given twice, as a relation on the
numbers in HOL and as a term of \rga, which an antecedent can
contain.  The simplest package gives every rank the usual order of
the numbers.  A package is \emph{valued} when each term computes its
relation and the relation is a strict weak order with nothing below
$0$ (Definition~\ref{def:package}); the simplest package is valued.

A \emph{control} is a counterexample of a particular form: a choice
of constants, antecedents and orders at which exactly one hypothesis
of the soundness theorem fails and the rules derive the contradiction
$0=1$ (\S\ref{sec:controls}).  In the first control, for instance,
the antecedent of a constant at a slot is that constant's own
rule-implication at the same slot with the consequent $0=1$, so that
nothing goes down, and the rules derive $0=1$ by the argument of
Curry's paradox.  There are
three controls of this form, one per
hypothesis, and a fourth of another kind for the slot premise, the
proviso that the slots are provably numbers.  A fifth control, of a
third kind, drops nothing and adds a rule: an induction rule for a
table constant, at a table that satisfies every hypothesis
(\S\ref{sec:indrule}).  A sixth control, of the kind of the fourth,
removes one condition of the grammar of the fixed-point rule
(\S\ref{sec:gfix}).

The answer has three parts.
\begin{itemize}
\item \emph{Safety.}  At every table over a valued order package the
  host is, like \iga, sound and complete for its certificate
  evaluation (completeness holds by construction; soundness is the
  content), and it does not derive $0=1$; at the empty table the
  host is \iga (\cref{thm:sound,thm:complete,thm:empty}).  Each hypothesis of the
  soundness theorem has a control (\cref{thm:controls}).  At the
  fourth control every hypothesis holds, and the rules with the slot
  premises removed from the introduction rule derive $0=1$
  (\cref{prop:strict}).  At the fifth control, the parity table of
  \S\ref{sec:tables}, whose one antecedent mentions its own constant
  under a guard, every hypothesis holds as well; the hosts
  extended by an induction rule for the table constant derive $0=1$,
  and that rule is not admissible in the hosts (\cref{prop:indrule}).
  At the sixth control, the table of the fourth, the host whose
  fixed-point rule has the condition on slots removed from its
  grammar, so that a body may apply its recursion variable inside a
  slot, derives $0=1$, while the host with the unchanged rule at that
  table is sound (\cref{prop:slotgram}).
\item \emph{Gain.}  Where the antecedents serve accessibility in a
  notation order or truth of a coded sentence, the host derives
  sentences that \iga does not derive: well-foundedness sentences for
  five notation orders, one of which is a family with an order and a
  sentence for each level $k \ge 1$ of Buchholz's notation, and
  \iga's consistency sentence.
  Each such claim is a pair of theorems: a derivation in the host,
  and a non-derivability fact for \iga proved in HOL
  (\cref{thm:veblen,thm:four,thm:conIGA}; \cref{tab:rows}).  G\"odel's
  second incompleteness theorem holds at the hosts: at every table with primitive
  recursive coders over a valued order package, and so at every
  finite table over such a package, the host does not derive the
  consistency sentence of its own checker (\cref{thm:g2} at finite
  tables, where the checker is written out; \S\ref{sec:goedel} for
  the general form, in which the checker reads the table through
  indices and the statement holds at every choice of indices that
  satisfies the checker's interface).  Along a family of tables
  $\Tn 0, \Tn 1, \ldots$, and along the bounds of one table whose
  truth constant has a level slot, each host derives a named
  consistency sentence that the host one step down does not derive
  (\cref{thm:family,thm:lane}).  With the bounds taken along a
  notation order in the place of the order of the numbers, the host
  at a bound $b$ derives the named consistency sentence of a number
  $a$ exactly when $a$ is below $b$ in the notation order
  (\cref{thm:lanecnf}); a bound can then be the code of $\omega$,
  which has the code of every natural number below it.  At the level
  tables the truth constant also names classes, with membership read
  as truth at a level.  For the classes that one fixed formula names
  at the levels, the \emph{level classes}, the unbounded hosts derive
  that the level class at a level $u$ is a member of the level class
  at each closed level that they derive to be above $u$, they derive
  these
  memberships at one upper level as one sentence quantified over the
  lower level, and from the membership of a level class in itself
  they derive $0=1$
  (\cref{prop:classmem,prop:classall,prop:classset}).
\item \emph{No gain at \iga's grammar.}  The third part is about tables whose
  antecedents \iga already decides.  Say that
  \iga \emph{decides} a table when, in every context, it derives each
  antecedent decided at slots that it derives to be numbers
  (Definition~\ref{def:decides}).  \iga decides the predecessor
  table.  At a table of that kind whose antecedents are formulas of
  the base language, the host with \iga's own fixed-point grammar
  derives, at well-formed contexts, exactly what \iga derives in the
  base language (\cref{thm:decided}); a context, the set of
  hypotheses of a judgment, is \emph{well-formed} when its members
  are terms of the language, as against arbitrary syntax trees of the
  mechanization (\S\ref{sec:bg}).  With the full grammar, which
  has the added clause, the same holds for derivations in which every
  table constant carries its full number of arguments
  (\cref{thm:saturated}); the remaining case is open
  (\S\ref{sec:rfix}).  For the two tables at which the paper first
  obtains a new sentence, the Veblen table $\Tv$ and the
  truth-constant table $\Ttr$ of \cref{tab:rows}, it is a theorem
  that \iga does \emph{not} decide them (\cref{cor:notdecided}).
\end{itemize}

\paragraph{One table for many tasks.}
A user of a host does not have to construct a new table for each
task.  In the \emph{universal table} $\Tu$ every number from $1000$
on is a constant, and the code of a constant determines its own
antecedent, a formula template that may mention constants of lower
rank; choosing a table then amounts to writing down templates
(\S\ref{sec:table}).  The \emph{consolidated table} extends $\Tu$ by
constants with a level slot, which may mention themselves under the
guard.  It is one fixed, primitive recursive table, and its host is
sound over every valued order package.  One host, at this table,
derives the well-foundedness sentences of \cref{tab:rows} for
$\ltv$, $\ltbh$, $\ltk k$ and $\ltw$ together with \iga's
consistency sentence; a second version of the table, which admits
one more order, gives the sentence for $\ltq$; and admitting further
orders later invalidates no earlier derivation
(\cref{thm:ctable,thm:cderive}).  \S\ref{sec:using} is written for a
reader who wants to work in a host: it states four derived rules for
induction along a table constant and works one example through, step
by step, at the predecessor table.

\begin{table}[tp]
\centering
\footnotesize
\setlength{\tabcolsep}{4pt}
\begin{tabular}{@{}p{0.135\linewidth}>{\raggedright\arraybackslash}p{0.19\linewidth}>{\raggedright\arraybackslash}p{0.235\linewidth}>{\raggedright\arraybackslash}p{0.125\linewidth}>{\raggedright\arraybackslash}p{0.115\linewidth}p{0.065\linewidth}@{}}
\toprule
Sentence & In words & Table and kind of antecedent & Derived by & Not derived by & Theorem\\
\midrule
\multicolumn{6}{@{}l}{\emph{An antecedent that \iga decides}}\\[0.3ex]
none new
  & nothing new in the base language, at \iga's grammar and
    well-formed contexts
  & $\Tpd$: one constant; the equation $S\,y = x$
  & \multicolumn{2}{>{\raggedright\arraybackslash}p{0.25\linewidth}}{the host with \iga's grammar
    and \iga derive the same judgments}
  & \ref{thm:decided}\\
\midrule
\multicolumn{6}{@{}l}{\emph{Antecedents for accessibility in a notation order}}\\[0.3ex]
$\WF(\ltv)$
  & the Veblen notation order is well-founded
  & $\Tv$: one constant; \iga's accessibility atom of the order
  & host at $\Tv$ & \iga & \ref{thm:veblen}\\
$\WF(\ltbh)$
  & the same for Buchholz's notation, countable part at level~$1$
  & $\Tbh$: two constants; an accessibility atom and a comparison.
    This host also derives the sentence of the next row at $k = 1$
    and the termination sentence of level~$1$ of
    \S\ref{sec:cmp-term} (\cref{prop:bh1})
  & host at $\Tbh$ & \iga & \ref{thm:four}(1)\\
$\WF(\ltk k)$,\newline each $k \ge 1$
  & the same at level $k$
  & universal table $\Tu$: constants whose antecedents mention
    constants of lower rank
  & host at $\Tu$ & \iga & \ref{thm:four}(2)\\
$\WF(\ltw)$
  & the same at all finite levels
  & $\Tl$: four constants; one mentions itself under a guard
  & host at $\Tl$ & \iga & \ref{thm:four}(3)\\
$\WF(\ltq)$
  & the same for a notation indexed by its own countable terms
  & $\Tq$: the constants of $\Tl$; the self-mentioning antecedent
    begins with an accessibility conjunct
  & host at $\Tq$ & \iga & \ref{thm:four}(4)\\
\midrule
\multicolumn{6}{@{}l}{\emph{Antecedents for truth of a coded sentence}}\\[0.3ex]
$\ConIGA$
  & \iga's checker accepts no proof of $0=1$
  & $\Ttr$: two constants; truth for the language of \iga
  & host at $\Ttr$ & \iga & \ref{thm:conIGA}\\
$\Sn n$,\newline each $n$
  & the same for the checker of the host at $\Tn n$
  & $\Tn{n+1}$: truth for the language of $\Tn n$
  & host at $\Tn{n+1}$ & host at $\Tn n$ & \ref{thm:family}\\
$\Cona a$,\newline each $a$
  & the same for the checker of the host at $\Tlv$ and the bound
    $\Ba a$
  & level table $\Tlv$: truth at a level, with an accessibility
    conjunct
  & host at $\Tlv$ and a bound $\Ba b$, $a < b$
  & host at $\Tlv$ and $\Ba a$ & \ref{thm:lane}\\
$\Conc a$,\newline each $a$
  & the same for the checker of the host at $\Tlc$ and the bound
    $\Bc a$
  & level table $\Tlc$ at the order of Cantor normal form codes
  & host at $\Tlc$ and a bound $\Bc b$, $a$ below $b$ in the
    notation order
  & host at $\Tlc$ and $\Bc a$ & \ref{thm:lanecnf}\\
\bottomrule
\end{tabular}
\caption{The paper's results at named tables, by kind of antecedent.
In each row below the first, the named host derives the sentence from
no hypothesis, which is a derivation in that host, and the system of
the fifth column does not, which is a classical theorem about that
system.  ``Each'' is quantification in HOL.  The orders other than
the own-terms order are named after notation systems of the
literature; no order type is proved or used in any theorem;
\S\ref{sec:compare} uses cited order types and, for the own-terms
order, argues one bound from below.  \S\ref{sec:bg} explains
the sentences, and the tables are defined where they are used; the
Isabelle names are in the theorem headers and in
Appendix~\ref{app:stmts}.}
\label{tab:rows}
\end{table}

\paragraph{What is new, and what is restated.}
Four lines place the rows of \cref{tab:rows} against the \iga
paper~\cite{iga-paper}.
\begin{itemize}
\item \emph{$\ltv$, $\ltbh$ and $\ltk k$: restated by one schema.}
  The \iga paper derives these three well-foundedness sentences in
  extensions of \iga by bivalence rules for accessibility atoms, and
  shows those extensions proof-grounded.  The hosts derive the same
  sentences by one schema, with a rule-implication in the place of
  each use of a bivalence rule.  For the Veblen row the relation is
  an equality on the base language: at well-formed contexts and
  conclusions of \rga, the host at $\Tv$ with \iga's fixed-point
  grammar has the same judgments as \iga with the bivalence rule for
  $\Acc_{\ltv}$ (\cref{thm:eqgiv}).  No such equality is stated for
  the rows of $\ltbh$ and $\ltk k$.
\item \emph{$\ltw$: new without an adopted claim.}  The \iga paper
  obtains $\WF(\ltw)$ from an adopted claim, a sentence added as an
  axiom, and gives no derivation of $\WF(\ltw)$ from rules.  The host at $\Tl$ derives $\WF(\ltw)$ from no
  hypothesis.
\item \emph{$\ltq$: new.}  The \emph{own-terms order} $\ltq$ is the
  order of a notation system whose levels are indexed not by numbers
  but by the system's own countable terms, and which extends
  Buchholz's system at level $\omega$ (\S\ref{sec:four}).  It does
  not occur in the \iga paper.
\item \emph{$\ConIGA$ and the sentences $\Sn n$: derived in
  proof-grounded systems.}  The \iga paper derives $\ConIGA$ in \iga
  with bivalence of the truth term.  That paper shows the extended
  system sound for a \emph{closed-off model} (a model of that paper
  in which a fixed-point atom can be false at a point that nothing
  grounds, where the omega-model gives the atom no value) and not
  sound for the omega-model~\cite[theorem
  \isn{up\_itb\_not\_omega\_sound}]{iga-paper}, and remarks that the
  extended system ``is not proof-grounded either''.  \lab{hol} That
  consequence is a theorem of the development: no step relation that
  contains the step relation of \iga with bivalence of the truth term
  is sound for a certificate-grounded evaluation, in the form in
  which that paper's development states soundness for such an
  evaluation (\isn{itb\_not\_proof\_grounded}).  The hosts at $\Ttr$
  and at the tables $\Tn n$ are hosts at finite tables over a valued
  order package, so \cref{thm:pg} applies to them: these hosts are
  proof-grounded.  The host at $\Ttr$ also derives a closed
  reflection sentence for \iga, stated with \iga's truth term, which
  \iga does not derive (\cref{prop:rfn}).
\end{itemize}
Two further results are new and belong to no row of \cref{tab:rows}.  \lab{hol} An
intuitionistic calculus for finitely many accessibility definitions,
with implication at every formula, is interpreted in the host at
$\Tu$ (\cref{thm:interp}).  \lab{hol} And the bound theorem of
section~4 of~\cite{buchholz87independence} is proved in HOL.
Buchholz states it for the classical theories $\mathrm{ID}_v$ of
$v$ times iterated inductive definitions: it bounds the witnesses of
their $\Pi^0_2$ theorems, and it is the source of the comparisons
with these theories in \S\ref{sec:compare}.  The development proves
it for derivability predicates that it defines after these theories,
by a calculus and an axiom set, at every finite level and at $\omega$
(\cref{thm:b87}); the step from such a predicate to the classical
theory is argued and not mechanized.

\paragraph{Strength, in brief.}
The hosts derive well-foundedness of orders of standard ordinal
notation systems and of an order that extends Buchholz's system at
level $\omega$.  For that last sentence and for a termination
sentence of first-order arithmetic, a machine-checked bound theorem
and short cited and argued steps give that $\mathrm{ID}_\omega$ and
$(\Pi^1_1\text{-}\mathrm{CA})+\mathrm{BI}$ do not prove them.  The theorems of the paper themselves compare the hosts
with \iga, with \iga extended by a bivalence rule of the \iga paper,
and with one another: separations by a named sentence (``system $A$
derives $\varphi$; system $B$ does not''), inclusions of judgments
and equalities of judgments on the base language
(\cref{thm:veblen,thm:four,thm:conIGA,thm:family,thm:lane,thm:lanecnf,thm:decided,thm:eqgiv}),
and one interpretation (\cref{thm:interp}).  The step from a
mechanized theorem to a classical theory is always cited or argued.
No theorem assigns an ordinal to a host, for two reasons: the
development mechanizes ordinal notations and their orders, and not
the ordinals that the notations denote; and the results bound the
hosts from below only, through the sentences that the hosts derive,
among them the well-foundedness of notation orders, while bounds from
above on the hosts are open and are predicted only.

Classical theories enter
in \S\ref{sec:compare}, whose statements carry labels: \lab{hol} for
a theorem checked in HOL (the status that theorem headers call
\textsc{[classical]}), \lab{derived} for a derivation in the named
system, \lab{cited} for a theorem of the literature, \lab{argued} for
an argument that is not mechanized, and \lab{predicted} for an
expectation.  Six lines place the results.
\begin{itemize}
\item \emph{The base system.}  \lab{hol; \iga paper} \iga derives
  accessibility along $\ltv$ at exactly the valid Veblen notations
  below $\varphi(\omega,0)$; \S\ref{sec:bg} quotes the theorem.
  \lab{derived, hol; \iga
  paper} \iga derives the consistency sentence of a checker for Peano
  Arithmetic that accepts a proof of every theorem of Peano
  Arithmetic, and if Peano Arithmetic derives $0=1$ then \iga derives
  $0=1$~\cite[theorems \isn{gi\_ConPA}, \isn{pa\_ChkPAr\_complete} and
  \isn{gi\_ConPA\_relative}]{iga-paper}.  \lab{argued; \iga paper}
  The \iga paper argues that the soundness proof of \iga formalizes
  in the theory $\mathrm{ID}_1$ of one inductive definition
  (\S\ref{sec:cmp-con}).
\item \emph{Non-inclusions.}  \lab{cited, argued, hol} For each
  well-foundedness sentence of \cref{tab:rows}, for $\ConIGA$, and
  for the termination sentences of first-order arithmetic that hosts
  derive (\S\ref{sec:cmp-term}), \cref{tab:compare} names classical
  theories that, by citation or argument, do not prove the classical
  reading of the sentence: among them $\mathrm{ATR}_0$ for $\ltv$,
  $\mathrm{ID}_k$ for $\ltk k$, and $\mathrm{ID}_\omega$ and
  $(\Pi^1_1\text{-}\mathrm{CA})+\mathrm{BI}$ for $\ltq$.
\item \emph{The bound theorem.}  \lab{hol} For the rows other than
  those of $\ltv$ and $\ConIGA$, what HOL checks is the bound theorem
  of Buchholz for the theories of iterated inductive
  definitions~\cite[Thm.~4.0]{buchholz87independence}, proved for
  derivability predicates that the development defines
  (\cref{thm:b87}), with non-derivability theorems for these
  predicates; the step from a predicate to a classical theory is
  argued.
\item \emph{The other direction.}  \lab{hol} At every table with
  primitive recursive coders over a valued order package, the host
  derives neither $\Hlt x \vee \neg \Hlt x$ nor either disjunct, for some
  sentence $\Hlt x$ of the halting family (\cref{prop:re},
  \cref{cor:props}); a classical theory proves that instance of
  excluded middle.
\item \emph{An interpretation.}  \lab{hol} An intuitionistic calculus
  for finitely many accessibility definitions is interpreted in the
  host at $\Tu$ (\cref{thm:interp}, \S\ref{sec:interp}).  \lab{cited,
  argued} A chain from two cited theorems leads from the $\Pi^0_2$
  theorems of $\mathrm{ID}_k$, for each finite $k$, to derivations of
  this host (\S\ref{sec:cmp-other}).
\item \emph{The upper side.}  \lab{predicted} The paper has no
  upper-bound theorem; \S\ref{sec:cmp-upper} describes an
  unmechanized argument, which covers no table with self-mention.
\end{itemize}

\paragraph{Scope.}
Each theorem states its own limits where the theorem stands.  Three
limits bear on the results as this introduction states them.
\begin{itemize}
\item \emph{Indexed statements.}  Where a statement is indexed (``for
  every $k \ge 1$'', ``for every $n$'', ``for every $a < b$''), the
  index is quantified in HOL: the result is a family of derivations,
  one per value, and not one sentence of a host with a quantifier
  over the index.  At the union of the tables $\Tn n$ each $\Sn n$ is
  derived, one derivation per $n$ (\S\ref{sec:family}); no
  consistency sentence of the host at the union, and no consistency
  sentence that quantifies over a level, is built.  The paper does
  derive sentences of a host that quantify over a level, none of
  them a consistency sentence: for instance the uniform termination
  sentence at $\Tl$ (\S\ref{sec:cmp-term}) and, at the level tables,
  sentences about truth at a level (\cref{thm:open}).
\item \emph{Consistency sentences.}  A statement about a consistency
  sentence concerns the sentence of a particular checker, and not
  every sentence that expresses the consistency of the system.  That
  a host derives the consistency sentence of a second host says that
  the second host is consistent only classically, through the
  faithfulness of the checker.
\item \emph{Truth.}  A truth term of this paper is truth for a
  language and is not a derivability predicate.  In the family of
  \S\ref{sec:family} a truth constant's antecedent is truth for the
  language of the table before; at the
  level tables, truth at a level reads the rule-implications of the
  table's constants at lower levels only.
\end{itemize}

\paragraph{Reading the metatheory.}
The host is a deeply embedded object calculus: its terms and proof
lists are data of Isabelle/HOL, and HOL is the meta level.  Every
metatheoretic statement here has one of two forms, and the paper says
which.  A \emph{classical} statement is a theorem of HOL about a
system: soundness, consistency, an equality of
two derivability relations, or the fact that a system does
\emph{not} derive a sentence.  A \emph{derivation} is what a system
itself derives, at the object level, and the paper names the deriving
system each time: ``the host at $\Tv$ derives \ldots'', ``\iga does
not derive \ldots''.  The mechanization states a derivation as a HOL
theorem of the form $\Gamma \hst{T} \varphi$, whose content is the
existence of a finite proof object of the host
(Appendix~\ref{app:mech}).  The two forms are the object level and
the meta level of a deep embedding, with one refinement: a statement
of the object level always names the system whose proof object
exists.  Numbered statements carry a tag in brackets:
\textsc{[classical]}, or the name of the deriving system, or both
where its parts differ in kind.

\paragraph{Mechanization.}
Every theorem of \S\ref{sec:ri}--\S\ref{sec:interp} is checked in
Isabelle/HOL, and so is every statement of \S\ref{sec:compare} that
carries the label \lab{hol} or \lab{derived}, \cref{prop:calib}
and \cref{thm:b87} among them.  The main text states each result in the notation
$\Gamma \hst{T} \varphi$ and prints a literal Isabelle statement only
in the few places where one reads easily; a theorem header carries a few
Isabelle names.  Appendix~\ref{app:stmts}, ``Statements as
checked'', prints the literal statements, generated from the theory
sources, with an index that lists for each numbered statement the
Isabelle facts behind it.

\paragraph{AI disclosure.}
The machine-checked proofs and the first drafts of this paper's text
were produced with substantial assistance from Claude models from
Anthropic, working under the direction and review of the author; the
section ``Artifact and AI-assistance disclosure'' before the
references gives the details.  The statements a reader
must trust are those printed in Appendix~\ref{app:stmts}, together
with the definitions of \S\ref{sec:ri}; the author reviewed these
definitions and theorems.

\paragraph{Road map.}
\S\ref{sec:bg} recalls what the paper uses of
\rga and \iga.  \S\ref{sec:ri} defines the rule-implication, tables
and the host, on the predecessor table, and gives a control for the
condition on slots in the grammar of the fixed-point rule.  \S\ref{sec:sound} proves the
host sound, complete for its evaluation and consistent, and gives the
other controls, the last of them an induction rule for a table constant
(\S\ref{sec:indrule}).  \S\ref{sec:using} shows how one works in a host, with two
derivations at the predecessor table step by step.
\S\ref{sec:acc} treats the accessibility antecedents: the five
well-foundedness sentences, with the Veblen order in most detail, and
one table for all of them; \cref{fig:systems}, at the head of that
section, is a map of the systems of the paper and of the sentences
that compare them.  \S\ref{sec:truth} treats the truth
antecedents: \iga's consistency sentence, second incompleteness at a
host, the family $\Tn n$, the level table with its bounds, two
sentences about truth that quantify over the level
(\S\ref{sec:open}), the bounds along a notation order
(\S\ref{sec:lanecnf}), and the level classes (\S\ref{sec:classes}).
\S\ref{sec:decided} states the theorem on decided antecedents and an
open question.  \S\ref{sec:interp} interprets an intuitionistic
calculus of accessibility definitions in one host.
\S\ref{sec:compare} is the labeled section of classical comparison
points: what is compared and how (\S\ref{sec:cmp-how}), the
termination sentences with the bound theorem for the development's
derivability predicates (\S\ref{sec:cmp-term}), a table of
comparison points with one or two paragraphs for each row
(\S\ref{sec:cmp-rows}), the upper side (\S\ref{sec:cmp-upper}) and
the other direction (\S\ref{sec:cmp-other}).  \S\ref{sec:related} discusses
related work and \S\ref{sec:concl} concludes with the open questions.
Appendix~\ref{app:mech} describes the mechanization and its checks,
Appendix~\ref{app:ctable} the consolidated table,
Appendix~\ref{app:hydra} the hydra readings of two sentences of
\S\ref{sec:compare}, Appendix~\ref{app:omitted} further results of the
development, Appendix~\ref{app:proofs} proofs in mathematical English
that follow the mechanized proofs (in full for the results of
\S\ref{sec:sound}, the derived rules of \S\ref{sec:using}, the Veblen
theorem, the truth antecedents, the family, the decided tables and
the parity table with the induction-rule control of
\S\ref{sec:indrule}; as sketches for the four
further orders, the consolidated table, the level table and the
comparison), and
Appendix~\ref{app:stmts} the statements as checked.
\Cref{tab:tables} lists the named tables of the paper, each with its
antecedents in a phrase and with the places that define and use it.

\begin{table}[tbp]
\centering
\footnotesize
\setlength{\tabcolsep}{4pt}
\begin{tabular}{@{}>{\raggedright\arraybackslash}p{0.125\linewidth}>{\raggedright\arraybackslash}p{0.535\linewidth}>{\raggedright\arraybackslash}p{0.105\linewidth}>{\raggedright\arraybackslash}p{0.175\linewidth}@{}}
\toprule
Table & Constants and antecedents & Defined & Statements that use it\\
\midrule
$\emptyset$, the empty table
  & no constant; the host is \iga
  & \cref{thm:empty} & \cref{thm:empty}\\
$\Tpd$, the predecessor table
  & $\kc{pd}$, two slots: the equation $S\,y = x$
  & \S\ref{sec:rows}, \S\ref{sec:tables}
  & \S\ref{sec:worked}; \cref{thm:decided}\\
the parity table
  & $\kc c$, one slot: a universal statement that mentions $\kc c$
    itself at the predecessor of the slot, under a guard
    literal~\eqref{eq:anteodd}
  & \S\ref{sec:tables}
  & \S\ref{sec:eval}; \cref{prop:indrule}\\
$\Tv$, the Veblen table
  & $\kc V$, one slot: \iga's accessibility atom $\Acc_{\ltv}$ at
    the slot
  & \S\ref{sec:veblen}
  & \cref{thm:veblen,thm:eqgiv}, \cref{cor:notdecided}\\
$\Tbh$
  & $\kc A$, one slot: the accessibility atom $\Acc_{\ltbh}$ at the
    slot; $\kc R$, two slots: the comparison of a restricted order
  & \S\ref{sec:four}, \cref{tab:four}
  & \cref{thm:four}(1), \cref{prop:bh1}\\
$\Tu$, the universal table
  & every number from $1000$ on is a constant; the antecedent is the
    template that the code determines, which mentions only constants
    of lower rank, and $0=1$ at a code that determines no such
    template
  & \S\ref{sec:table}
  & \cref{thm:four}(2), \cref{thm:interp}\\
$\Tl$
  & $\kc K$, three slots: the antecedent~\eqref{eq:anteK}, which
    mentions $\kc K$ itself at lower levels under a guard literal;
    three further constants
  & \S\ref{sec:tables}, \S\ref{sec:four}
  & \cref{thm:four}(3)\\
$\Tq$, the own-terms table
  & the constants of $\Tl$ over a package whose comparison term is
    $\ltq$; the antecedent of $\kc K$ begins with the conjunct
    $\Acc_{\ltq}$ at its level
  & \S\ref{sec:four}
  & \cref{thm:four}(4)\\
$\Tc$ and $\Tcq$, the consolidated table
  & every number from $1000$ on is a constant; among the kinds of
    constants are a plain kind, as in $\Tu$, and a leveled kind,
    whose antecedent is an accessibility conjunct followed by a
    template; $\Tcq$ admits leveled constants at the order $\ltq$ as
    well
  & \S\ref{sec:table}, App.~\ref{app:ctable}
  & \cref{thm:ctable,thm:cderive,thm:pg}\\
$\Ttr$, the truth-constant table
  & $\kc U$, one slot: \iga's truth term $\Tr$ at a code; $\kc H$,
    two slots: truth of the entries of a coded hypothesis list
  & \S\ref{sec:conIGA}
  & \cref{thm:conIGA}, \cref{prop:rfn}, \cref{cor:notdecided}\\
$\Tn n$, the family, with $\Tn 0 = \Ttr$
  & $\kc U_j$ and $\kc H_j$ for $j \le n$: truth, and truth of
    hypothesis lists, for \iga's language at $j = 0$ and for the
    language of $\Tn{j-1}$ at $j \ge 1$
  & \S\ref{sec:family}
  & \cref{thm:family}\\
$\Tlv$, the level table
  & $\kc U$, a level and a code: the level is accessible in the order
    of the numbers and the coded sentence is true at the level;
    $\kc H$, its companion for hypothesis lists
  & \S\ref{sec:level}, \cref{tab:level}
  & \cref{thm:lane,thm:open}; \S\ref{sec:classes}\\
$\Tlc$
  & the level table with the order $\ltc$ of Cantor normal form codes
    in the place of the order of the numbers
  & \S\ref{sec:lanecnf}
  & \cref{thm:lanecnf}\\
the data of the controls
  & $\kc c$, one slot.  First control: its own rule-implication with
    the consequent $0=1$~\eqref{eq:curry}; no table.  Second and
    third: that rule-implication at lower slots, under a
    guard~\eqref{eq:yablo}; no table along an order that is not
    well-founded, and a table over a package that is not valued when
    the reading is changed.  Fourth and sixth: the slot itself; a
    table.  The fifth control is at the parity table
  & \S\ref{sec:wrong}, \S\ref{sec:controls}
  & \cref{thm:controls}, \cref{prop:strict,prop:slotgram}\\
\bottomrule
\end{tabular}
\caption{The named tables.  The second column gives the constants
with their slots and, after a colon, each antecedent in a phrase;
the third column says where the table is defined.  \Cref{tab:rows}
lists the sentences derived at the tables.}
\label{tab:tables}
\end{table}

\section{Background: \rga and \iga}
\label{sec:bg}

This section recalls what the rest of the paper uses of the two base
systems.  The full accounts are the \rga paper~\cite{rga-paper}, the
companion papers on internal reasoning~\cite{ford-conrga} and on
G\"odel's theorems~\cite{goedel-paper}, and the \iga
paper~\cite{iga-paper}; nothing in this section is new.  Throughout,
$\bar n$ is the numeral of the number $n$ and $\lceil t \rceil$ the
numeral that codes the expression $t$.

\paragraph{Terms, values and judgments.}
\rga has one syntactic category.  A term is built from variables,
zero and successor, a recursor, one binder $\lambda$, application,
equality, negation, disjunction, and the universal combinator $\cA$;
there are no separate formulas.  The mechanization represents syntax
by trees in which an operator symbol may carry any list of arguments.
A tree is \emph{well-formed} when it is a term in the sense just
given, with each constructor at its number of arguments, where the
constructors include one more constant, $\bot$, which has no value;
and a \emph{context}, the set of hypotheses of a judgment, is
well-formed when its members are (\isn{wft}, \isn{wfc}).  A closed term computes by head
reduction and may arrive at a numeral, its \emph{value}, or run
forever.  The numerals $1$ and $0$ serve as true and false, and a
term with no value is neither.  A universal $\cA \cdot u$, also
written $\forall y.\,u\cdot y$ below, speaks about every numeral
instance $u \cdot \bar n$.  A judgment $\Gamma \ent c$ has a finite
set $\Gamma$ of hypotheses; besides ``$c$ is true'' two derived
judgment forms recur: $\Gamma \ent c\NN$, ``$c$ is a number'', and
$\Gamma \ent c\BB$, ``$c$ is \emph{decided}'', which is to say that
$c$ has the value $0$ or $1$.  Since \rga has only terms, the paper
says \emph{formula} or \emph{sentence} for a term used as a
statement.  Primitive recursive functions are available as terms of
\rga: each is named by a finite syntax tree, its \emph{index}, and
compiles to a provably total term.  The paper writes
$\Gamma \rgad c$ for derivability in \rga, and calls \rga's language
the \emph{base language}.

\paragraph{Fixed points and \iga's rule.}
Self-reference is a defined term, a self-application: $\fix\,\Phi$
head-reduces to $\Phi$ applied to $\fix\,\Phi$.  A \emph{body} $\Phi$
has a recursion variable $w$ and a point variable $x$.  Positivity is
a pair of predicates on bodies, \emph{positive in $w$} and
\emph{negative in $w$}, defined together by five
clauses~\cite{iga-paper}:
\begin{itemize}
\item a term in which $w$ does not occur is both positive and
  negative;
\item $w \cdot u$ is positive when $u$ is a \emph{numeral expression}:
  the point variable, a variable bound by a quantifier inside the
  body, zero, or a successor of a numeral expression;
\item $\neg b$ is positive when $b$ is negative, and negative when $b$
  is positive;
\item $b \vee c$ is positive when $b$ and $c$ are, and negative when
  $b$ and $c$ are;
\item $\forall y.\,b$ is positive when $b$ is, and negative when $b$
  is.
\end{itemize}
So the recursion variable occurs only under disjunction, universal
quantification and an even number of negations, and every occurrence
of $w$ is applied to a numeral expression.  \iga is \rga with one more
rule, fixed-point induction at positive bodies:
\begin{equation}\label{eq:gfix}
  \frac{\Gamma \ent (\fix\,\Phi)\cdot x \qquad
        \Gamma \ent x\NN \qquad
        i\NN,\ \Phi[c](i),\ \Gamma \ent c(i)}
       {\Gamma \ent c(x)}
  \quad (\Phi \text{ positive},\ i \text{ fresh}).
\end{equation}
Here the \emph{motive} $c$ is any formula with one distinguished
variable, and $\Phi[c](i)$ is the body with the motive in place of
the recursion variable.  The rule says that the fixed point of a
positive body is the least predicate closed under the body: it is
induction on an inductively defined predicate.  The
paper writes $\Gamma \igad c$ for derivability in \iga.

\paragraph{The rules.}
\Cref{fig:base-rules} shows the rules of the two base systems in the
notation of this paper, each with the name of its Isabelle rule: the
42 primitive rules of \rga, \iga's rule~\eqref{eq:gfix} with all its
side conditions, and two derived rules of \rga, conditional proof at
a decided hypothesis and modus ponens, which are the rules that the
two rules of \S\ref{sec:rows} are read against.  A derivation is a
\emph{proof list}: a finite list of judgments, each of which follows
by one rule from judgments earlier in the list, and $\Gamma \ent c$
holds when such a list ends in that judgment.

\begin{figure}[p]
\centering
\footnotesize
\newcommand{\fr}[3]{\ensuremath{\dfrac{#2}{#3}}\,{\scriptsize\isn{#1}}}
\newcommand{\fd}[3]{\ensuremath{\dfrac{#2}{#3}}\,{\scriptsize\isn{#1}$^\dagger$}}
\newcommand{\fhd}[1]{\par\vspace{0.8ex}\noindent\makebox[\linewidth][l]{\textit{#1}}\par\vspace{0.4ex}}
\newcommand{\wfm}{\ \mathrm{wf}}
\newcommand{\fsb}[3]{#1\{#2/#3\}}
\newcommand{\rsep}{\hspace{1.4em}}
\newcommand{\rrow}{\par\vspace{1.0ex}}
\hrule\vspace{0.8ex}
$a\NN \,\equiv\, (a = a)$ \rsep
$a\BB \,\equiv\, a \vee \neg a$ \rsep
$a \neq b \,\equiv\, \neg(a = b)$ \rsep
$a \wedge b \,\equiv\, \neg(\neg a \vee \neg b)$
\vspace{0.8ex}\hrule
\fhd{Structural rules}
\fr{pr\_hyp}{c\wfm}{c,\, \Gamma \ent c} \rsep
\fr{pr\_wk1}{\Gamma \ent c}{a,\, \Gamma \ent c} \rsep
\fr{pr\_cut}{\Gamma \ent a \quad a,\, \Gamma \ent c}{\Gamma \ent c} \rsep
\fr{pr\_sub1}{\Gamma \ent c \quad \Gamma \wfm \quad c \wfm \quad s \wfm}
   {\fsb{\Gamma}{s}{v} \ent \fsb{c}{s}{v}}
\fhd{Truth values}
\fr{pr\_true\_eqI}{\Gamma \ent a}{\Gamma \ent a = 1} \rsep
\fr{pr\_true\_eqE}{\Gamma \ent a = 1}{\Gamma \ent a} \rsep
\fr{pr\_false\_eqI}{\Gamma \ent \neg a}{\Gamma \ent a = 0} \rsep
\fr{pr\_false\_eqE}{\Gamma \ent a = 0}{\Gamma \ent \neg a}
\fhd{Negation and disjunction}
\fr{pr\_negE}{\Gamma \ent \neg a \quad \Gamma \ent a \quad c \wfm}{\Gamma \ent c} \rsep
\fr{pr\_dnegI}{\Gamma \ent a}{\Gamma \ent \neg\neg a} \rsep
\fr{pr\_dnegE}{\Gamma \ent \neg\neg a}{\Gamma \ent a} \rsep
\fr{pr\_disjI1}{\Gamma \ent a \quad b \wfm}{\Gamma \ent a \vee b}
\rrow
\fr{pr\_disjI2}{\Gamma \ent b \quad a \wfm}{\Gamma \ent a \vee b} \rsep
\fr{pr\_disjI3}{\Gamma \ent \neg a \quad \Gamma \ent \neg b}{\Gamma \ent \neg(a \vee b)} \rsep
\fr{pr\_disjE2}{\Gamma \ent \neg(a \vee b)}{\Gamma \ent \neg a} \rsep
\fr{pr\_disjE3}{\Gamma \ent \neg(a \vee b)}{\Gamma \ent \neg b}
\rrow
\fr{pr\_disjE1}{\Gamma \ent a \vee b \quad a,\, \Gamma \ent c \quad
   b,\, \Gamma \ent c}{\Gamma \ent c}
\fhd{Equality}
\fr{pr\_eq\_refl1}{\Gamma \ent a\NN}{\Gamma \ent a = a} \rsep
\fr{pr\_eq\_refl2}{\Gamma \ent a = a}{\Gamma \ent a\NN} \rsep
\fr{pr\_eq\_sym}{\Gamma \ent a = b}{\Gamma \ent b = a} \rsep
\fr{pr\_ne\_sym}{\Gamma \ent a \neq b}{\Gamma \ent b \neq a}
\rrow
\fr{pr\_eq\_subs}{\Gamma \ent a = b \quad \Gamma \ent \fsb{p}{a}{v} \quad p \wfm}
   {\Gamma \ent \fsb{p}{b}{v}} \rsep
\fr{pr\_eqTI}{\Gamma \ent a\NN \quad \Gamma \ent b\NN}{\Gamma \ent (a = b)\BB} \rsep
\fr{pr\_eqTE}{\Gamma \ent (a = b)\BB}{\Gamma \ent a\NN \wedge b\NN}
\fhd{Numbers}
\fr{pr\_0}{}{\Gamma \ent 0\NN} \rsep
\fr{pr\_suc\_TI}{\Gamma \ent a\NN}{\Gamma \ent S\,a\NN} \rsep
\fr{pr\_suc\_TE}{\Gamma \ent S\,a\NN}{\Gamma \ent a\NN} \rsep
\fr{pr\_suc\_ne0}{\Gamma \ent a\NN}{\Gamma \ent S\,a \neq 0} \rsep
\fr{pr\_bot\_TE}{\Gamma \ent \bot\NN \quad p \wfm}{\Gamma \ent p}
\rrow
\fr{pr\_suc\_eqE}{\Gamma \ent S\,a = S\,b}{\Gamma \ent a = b} \rsep
\fr{pr\_suc\_neI}{\Gamma \ent a \neq b}{\Gamma \ent S\,a \neq S\,b} \rsep
\fr{pr\_suc\_neE}{\Gamma \ent S\,a \neq S\,b}{\Gamma \ent a \neq b}
\rrow
\fr{pr\_nat\_ind}{\Gamma \ent \fsb{c}{0}{v} \quad
   v\NN,\ c,\ \Gamma \ent \fsb{c}{S\,v}{v} \quad
   \Gamma \ent a\NN \quad c \wfm \quad v \text{ not free in } \Gamma}
   {\Gamma \ent \fsb{c}{a}{v}}
\fhd{Conversion and the recursor}
\fr{pr\_conv}{\Gamma \ent c' \quad c \leadsto c'}{\Gamma \ent c} \rsep
\fr{pr\_convE}{\Gamma \ent c \quad c \leadsto c'}{\Gamma \ent c'} \rsep
\fr{pr\_conv\_eq}{\Gamma \ent c'\NN \quad c \leadsto c'}{\Gamma \ent c = c'} \rsep
\fr{pr\_conv\_negE}{\Gamma \ent \neg c \quad c \leadsto c'}{\Gamma \ent \neg c'}
\rrow
\fr{pr\_R\_suc}{\Gamma \ent m\NN \quad
   \Gamma \ent (h \cdot m \cdot (\mathsf R \cdot g \cdot h \cdot m))\NN \quad g \wfm}
   {\Gamma \ent \mathsf R \cdot g \cdot h \cdot (S\,m) \;=\;
    h \cdot m \cdot (\mathsf R \cdot g \cdot h \cdot m)}
\fhd{The universal combinator (in \isn{pr\_allI} and \isn{pr\_not\_allE}, $y$ is a variable not free in $\Gamma$ and $u$, nor in $c$)}
\fr{pr\_allI}{y\NN,\ \Gamma \ent u \cdot y}{\Gamma \ent \cA \cdot u} \rsep
\fr{pr\_allE}{\Gamma \ent \cA \cdot u \quad \Gamma \ent a\NN}{\Gamma \ent u \cdot a} \rsep
\fr{pr\_not\_allI}{\Gamma \ent \neg(u \cdot a) \quad \Gamma \ent a\NN}{\Gamma \ent \neg(\cA \cdot u)}
\rrow
\fr{pr\_not\_allE}{\Gamma \ent \neg(\cA \cdot u) \quad
   y\NN,\ \neg(u \cdot y),\ \Gamma \ent c}{\Gamma \ent c}
\fhd{\iga's rule: fixed-point induction}
\fr{pr\_gfix}{\Gamma \ent (\fix\,\Phi)\cdot x \quad
   i\NN,\ \Phi[c](i),\ \Gamma \ent c(i) \quad
   \Gamma \ent x\NN \quad
   \Phi \text{ positive} \quad \Phi \wfm \quad c \wfm \quad
   i \text{ not free in } \Gamma,\ c,\ \Phi}
   {\Gamma \ent c(x)}
\fhd{Two derived rules of \rga}
\fd{ir\_impI\_bool}{\Gamma \ent a\BB \quad a,\, \Gamma \ent c}{\Gamma \ent \neg a \vee c} \rsep
\fd{ir\_mp}{\Gamma \ent \neg a \vee c \quad \Gamma \ent a \quad c \wfm}{\Gamma \ent c}
\par\vspace{1.2ex}\hrule
\caption{The rules of \rga and \iga.  The 42 rules above the last
two groups are the primitive rules of \rga, the clauses of the
inductive relation \isn{rga.derives}; \iga has the same 42 rules and
the rule \isn{pr\_gfix} (\isn{gi.derives}), which is
rule~\eqref{eq:gfix}.  The two rules marked $\dagger$ are derived in
\rga: conditional proof at a decided hypothesis, and modus ponens for
the conditional $\neg a \vee c$.  A rule name \isn{pr\_}$x$ is the
name of the clause, stated for proof lists; the same rule for the
entailment $\Gamma \ent c$ is \isn{ir\_}$x$ (\isn{ir\_0N} for
\isn{pr\_0}).  $\Gamma$ is a finite set of hypotheses and $a, \Gamma$
adds $a$ to it; ``$c$ wf'' says that $c$ is well-formed, and
``$\Gamma$ wf'' that every member of $\Gamma$ is; $c\{s/v\}$ is
$c$ with the term $s$ substituted for the variable $v$.  The line at
the top gives the abbreviations, by which the premise and the
conclusion of \isn{pr\_eq\_refl1}, and of \isn{pr\_eq\_refl2}, are
the same term.  $c \leadsto c'$ says that $c$
reduces to $c'$ by one head step (\isn{hstep}):
$(\lambda x.\,b)\cdot t \leadsto b\{t/x\}$ when $t$ is
well-formed; $\mathsf R \cdot g \cdot h \cdot 0 \leadsto g$ when $h$
is well-formed;
$\mathsf R \cdot g \cdot h \cdot (S\,\bar n) \leadsto
h \cdot \bar n \cdot (\mathsf R \cdot g \cdot h \cdot \bar n)$ at a
numeral $\bar n$ when $g$ is well-formed; and
$t \cdot u \leadsto t' \cdot u$ when $t \leadsto t'$.  In
\isn{pr\_gfix}, $\Phi$ is positive in the sense of the five clauses
of this section, and $\Phi[c](i)$ and $c(i)$ are as
in~\eqref{eq:gfix}.  The mechanization writes bound variables as
de~Bruijn indices: in \isn{pr\_allI} and \isn{pr\_not\_allE} the
variable $y$ is the index $0$, and $\Gamma$, $u$ and $c$ are lifted
past it, which the condition on $y$ renders here.}
\label{fig:base-rules}
\end{figure}

Two fixed points of \iga matter below.  For a closed term $R$
computing a binary relation, \emph{accessibility} is
\[
  \Acc_R \;\equiv\; \fix\,\bigl(\lambda w.\,\lambda x.\,
     \forall y.\ \neg R(y,x) \vee w \cdot y\bigr),
\]
so that $\Acc_R \cdot x$ unfolds to ``every $R$-predecessor of $x$ is
accessible''.  The \emph{well-foundedness sentence} of $R$ is
\[
  \WF(R) \;\equiv\; \forall x.\ \neg(x = x) \vee \Acc_R \cdot x ,
\]
which says that every number is accessible; the disjunct
$\neg(x = x)$ is never true and is there only because the sentence
is the \iga paper's $\WF(D,R)$ at the domain $D$ of all numbers.  The second fixed point is
the \emph{truth term} $\Tr$, the fixed point of a positive body
with clauses for the constructors of \rga's syntax: $\Tr$ applied to the code of a sentence
unfolds to the truth condition of that sentence.

\paragraph{Notation orders.}
An \emph{ordinal notation system} is a set of finite terms with a
decidable comparison, devised so that its terms name the ordinals
below some bound; coded as numbers, its comparison is a closed term
$R$ of \rga, and $\WF(R)$ says in one sentence that the comparison
has no infinite descent.  This paper takes well-foundedness
sentences from five such comparison terms: the Veblen
notation $\ltv$ of the \iga paper, three orders from Buchholz's
notation system~\cite{buchholz86new} as coded in the \iga paper's
development (the countable part at level $1$, $\ltbh$, at a finite
level $k$, $\ltk k$, and at all finite levels, $\ltw$), and the
\emph{own-terms order} $\ltq$, the comparison of a system whose
levels are indexed by its own countable terms.\footnote{The index
$k$ of $\ltk k$ is a level of Buchholz's system; it is not the rank
index $r$ of an order $\prec_r$ of an order package
(\S\ref{sec:tables}).}

\paragraph{Certificate evaluation; proof-grounded.}
\rga and \iga are each sound and complete for a
\emph{certificate-grounded} evaluation: an inductively defined
relation ``$t$ has value $r$ within $s$ steps'' in which a universal
$\cA\cdot u$ is true when every numeral instance is true \emph{and}
a certificate exists for the open instance.  For \iga the
certificates are \iga's own proofs: a universal is true when \iga
proves $u \cdot v$ at a fresh number variable $v$ and every instance
is true.  A
system that is sound and complete for such an evaluation, with its
own proofs as the certificates, is called
\emph{proof-grounded}~\cite{coind-paper,iga-paper}.\footnote{An evaluation of this kind, in which a clause asks
a derivation in the system itself besides truth, has the shape of an
Aczel-style slash, whose clause for the conditional asks such a
derivation~\cite{kleene62disjunction,aczel68saturated,troelstra73metamathematical};
\S\ref{sec:eval} and \S\ref{sec:related} take the comparison up.}  A second
notion is \emph{omega-grounded}: sound for the omega-model, in which
a universal is true when all its instances are.  \iga is
proof-grounded and omega-grounded~\cite{iga-paper}; the hosts of this paper are shown
proof-grounded.  The paper gives no omega-model for the language of
a host with its table constants; for the base language, a well-formed sentence
that a host over a valued order package derives from no hypothesis is
true in the omega-model (\isn{sri\_sound.sri\_base\_omega\_true},
used in \S\ref{sec:compare}).
\S\ref{sec:pg} states the form of the definition that this paper
uses for the hosts, which adds decidability of proofs.

\paragraph{Checkers and consistency sentences.}
\rga has a primitive recursive proof checker for itself, and \iga
one for \iga: a compiled term that decides whether a number codes a
valid proof of a coded sentence.  The checker is built from a list of
\emph{detectors} for the system's rules, each a primitive recursive
test that a proof step is an instance of a rule.  \iga's consistency sentence is
\[
  \ConIGA \;\equiv\; \forall p.\ \neg\, \mathrm{Chk}_{\mathrm{IGA}}(p, \lceil 0 = 1 \rceil),
\]
and \iga does not derive it, by G\"odel's second incompleteness
theorem for \iga, a classical theorem of the
development~\cite{goedel-paper,iga-paper}; \cref{thm:conIGA} quotes
the statement.

\paragraph{What \iga lacks.}
\iga has no conditional proof at a hypothesis it does not decide.  The
\iga paper shows what this costs on the Veblen notation.  \iga
derives, from no hypothesis, the accessibility atom $\Acc_{\ltv}$ at
the code of a valid notation exactly when the notation lies below
$\varphi(\omega,0)$, where $\varphi$ is the two-argument Veblen
function, and \iga does not derive $\WF(\ltv)$; these are two
classical theorems of that paper, proved from a \emph{stage-indexed
soundness theorem}~\cite[theorems
\isn{gi\_acc\_iff\_below\_pw} and
\isn{gi\_not\_WF\_gamma0}]{iga-paper}: in a refinement of the
omega-model in which truth is indexed by a \emph{stage}, a valid
Veblen notation, every sentence that \iga derives from no hypothesis
is true at a stage below $\varphi(\omega,0)$.  \Cref{thm:veblen} quotes the
second theorem.  \iga with one added rule,
bivalence of the accessibility atom $\Acc_{\ltv}$, derives
$\WF(\ltv)$.  The obstacle is
an induction motive of the form $\neg \Acc_{\ltv}(e) \vee \ldots$, an
implication written as a disjunction, which \iga can establish from
a hypothetical derivation only where it decides $\Acc_{\ltv}(e)$.  The rule-implication of the next section is a
conditional that such a motive can use without that decision.

\section{The Rule-Implication and Its Tables}
\label{sec:ri}

This section defines the rule-implication, the tables that give it
meaning, and the system that results, the host.  The predecessor
table of the introduction carries the two rules and the fixed-point
rule; the table conditions use richer examples, constants that
mention themselves, and \S\ref{sec:tables} brings in two, a small
one that the paper works through and the one that \S\ref{sec:acc}
uses.
\Cref{fig:rules} collects the rules.

\subsection{The rule-implication and its two rules}
\label{sec:rows}

Fix a set $E$ of new constants, each with an \emph{arity}
$\ar(\kc k)$.  The language of \rga extended by the constants of $E$
is called the \emph{extended language}; a constant is a term of it on
its own, and application is \rga's.  For a constant $\kc k$ of arity
$n$, terms $t_1,\ldots,t_n$ and a term $b$, the \emph{rule-implication}
\[
  \ri{\kc k}{t_1,\ldots,t_n}{b}
\]
is the constant applied to $t_1, \ldots, t_n$ and then to $b$; it is
the one formula former that the paper adds.  The
$t_i$ are its \emph{slots} and $b$ its \emph{consequent}; a constant
of arity $n$ thus carries its \emph{full number of arguments} when it
is applied to $n+1$ terms.  A constant applied to fewer arguments is
still a well-formed term of the extended language.  The two rules
below speak only of constants with their full number of arguments;
the others come up again in \S\ref{sec:decided}.

What a rule-implication says is fixed by an \emph{antecedent
function}: for each constant $\kc k$ and slots $\vec t$ a formula
$\ante(\kc k, \vec t\,)$ of the extended language.  At the predecessor
table there is one constant $\kc{pd}$ of arity $2$ with
\[
  \ante(\kc{pd}, x, y) \;=\; (S\,y = x),
\]
so $\ri{\kc{pd}}{x,y}{b}$ reads ``if $y$ is the predecessor of $x$,
then $b$''.  The two rules are an introduction and an elimination:
\begin{gather*}
  \frac{\Gamma \ent t_i\NN \ \ (1 \le i \le n) \qquad
        \ante(\kc k, \vec t\,),\ \Gamma \ent b}
       {\Gamma \ent \ri{\kc k}{\vec t}{b}}\ (\mathrm{I})
  \qquad\qquad
  \frac{\Gamma \ent \ri{\kc k}{\vec t}{b} \qquad
        \Gamma \ent \ante(\kc k, \vec t\,)}
       {\Gamma \ent b}\ (\mathrm{E})
\end{gather*}
Both rules carry two side conditions: $\kc k \in E$ with
$n = \ar(\kc k)$, and the \emph{language guard}, which says that
$\ri{\kc k}{\vec t}{b}$ is a well-formed term of the extended
language.  Rule (E) is modus ponens.  Rule (I) is conditional proof
with two restrictions.  The antecedent discharged is the one the
table assigns, not a formula of the prover's choosing; and the rule
asks that every slot be derivably a number in the same context, which
is the strictness of the title.  The word \emph{strict} is used as
for a strict function of a programming language, a function that is
applied only to evaluated arguments: the slot premises are a value
restriction on rule (I), with this difference, that a slot is a
term derivably a number in the context and need not be a
numeral.\footnote{The word is unrelated to the strict implication of
modal logic.}

At the predecessor table, rule (I) introduces
$\ri{\kc{pd}}{x,y}{b}$ in a context $\Gamma$ from three derivations:
$\Gamma \ent x\NN$, $\Gamma \ent y\NN$, and $S\,y = x,\ \Gamma \ent
b$.  Rule (E) recovers $b$ from the rule-implication and a derivation
of $S\,y = x$.

\begin{figure}[t]
\centering
\small
\setlength{\tabcolsep}{5pt}
\renewcommand{\arraystretch}{1.2}
\begin{tabular}{@{}c@{\qquad}c@{}}
\toprule
\emph{The rule at a table} & \emph{Its instance at the predecessor table}\\
\midrule
$\displaystyle
  \frac{\Gamma \ent t_i\NN \ \ (1 \le i \le n) \quad
        \ante(\kc k, \vec t\,),\ \Gamma \ent b}
       {\Gamma \ent \ri{\kc k}{\vec t}{b}}\ (\mathrm{I})$
&
$\displaystyle
  \frac{\Gamma \ent x\NN \quad \Gamma \ent y\NN \quad
        S\,y = x,\ \Gamma \ent b}
       {\Gamma \ent \ri{\kc{pd}}{x,y}{b}}$
\\[4.5ex]
$\displaystyle
  \frac{\Gamma \ent \ri{\kc k}{\vec t}{b} \quad
        \Gamma \ent \ante(\kc k, \vec t\,)}
       {\Gamma \ent b}\ (\mathrm{E})$
&
$\displaystyle
  \frac{\Gamma \ent \ri{\kc{pd}}{x,y}{b} \quad
        \Gamma \ent S\,y = x}
       {\Gamma \ent b}$
\\[4.5ex]
$\displaystyle
  \frac{\Gamma \ent (\fix\,\Phi)\cdot x \quad
        \Gamma \ent x\NN \quad
        i\NN,\ \Phi[c](i),\ \Gamma \ent c(i)}
       {\Gamma \ent c(x)}\ (\mathrm{Fix})$
&
$\displaystyle
  \frac{\Gamma \ent \Wri{\kc{pd}}(x) \quad
        \Gamma \ent x\NN \quad
        i\NN,\ \forall y.\,\ri{\kc{pd}}{i,y}{c(y)},\ \Gamma \ent c(i)}
       {\Gamma \ent c(x)}$
\\[3ex]
\midrule
\multicolumn{2}{@{}p{0.96\linewidth}@{}}{\emph{The added grammar clause.}
  A rule-implication $\ri{\kc k}{\vec s}{b}$ is positive in the
  recursion variable $w$ when $b$ is positive in $w$ and each $s_i$
  is a slot term: a variable bound inside the body, zero, or a
  successor of a slot term.  At the predecessor table the body
  $\forall y.\ \ri{\kc{pd}}{x,y}{w \cdot y}$ of $\Wri{\kc{pd}}$ is
  positive by this clause.}\\
\bottomrule
\end{tabular}
\caption{The rules that the host at a table has in addition to
\rga's rules, each beside its instance at the predecessor table.
Rules (I) and (E) carry the side conditions $\kc k \in E$,
$n = \ar(\kc k)$ and the language guard.  Rule (Fix) is \iga's
fixed-point rule~\eqref{eq:gfix} with the side conditions that $\Phi$
is positive in the grammar with the added clause and that $i$ is
fresh (\S\ref{sec:gfix}); its instance is taken at the body of
$\Wri{\kc{pd}}$.}
\label{fig:rules}
\end{figure}

\subsection{Two ways a table can go wrong}
\label{sec:wrong}

Not every antecedent function is safe.  Two examples show two ways in
which the two rules derive $0=1$; \cref{thm:controls} states both
exactly.

The first way is a circle.  Let one constant $\kc c$ of
arity $1$ have the antecedent
\begin{equation}\label{eq:curry}
  \ante(\kc c, t) \;=\; \ri{\kc c}{t}{0=1},
\end{equation}
its own rule-implication with a false consequent.  The two rules then
derive $0=1$ in five steps, Curry's paradox verbatim: rule (E) turns
the hypothesis $\ri{\kc c}{0}{0=1}$ into $0=1$, rule (I) discharges
that hypothesis, and rule (E) applies once more.

The second way is a descent that does not end.  Let the antecedent of
$\kc c$ at the slot $t$ mention $\kc c$ only at slots that a
comparison term $Q$ puts below $t$:
\begin{equation}\label{eq:yablo}
  \ante(\kc c, t) \;=\;
  \forall y.\ \neg Q(y,t) \;\vee\; y = 0 \;\vee\; \ri{\kc c}{y}{0=1} .
\end{equation}
The antecedent at $t$ says ``at every positive $y$ below $t$ the
antecedent is absurd'', and no instance mentions itself.  Now let $Q$
compute an order in which $0$ is below every positive number and the
positive numbers are in reverse order.  Every positive number then
has positive numbers below it, and the two rules again derive $0=1$,
by a finite argument in the style of Yablo's
paradox~\cite{yablo93paradox}, an infinite sequence of sentences each
of which says that all later ones are untrue.

A \emph{table} is an antecedent function under conditions that
exclude both examples.  The \emph{guard condition} excludes the
circle~\eqref{eq:curry}, and the \emph{accessibility condition}
excludes the descent~\eqref{eq:yablo} along an order that is not
well-founded.

\subsection{Tables and their two conditions}
\label{sec:tables}

The table conditions do not forbid self-mention.  An antecedent of a
constant will be allowed to mention the same constant, provided the
\emph{first} slot of the inner mention has gone down in some order.
The first slot of a constant is for this reason called its
\emph{level slot}, and its value a \emph{level}.  This is a second
use of the word: the levels of Buchholz's notation system
(\S\ref{sec:bg}) are another thing, and where the two uses meet the
paper says ``level of the notation'' for those.  Different constants
may descend along different orders, so a table comes with a family of
orders, one for each \emph{rank}, and assigns each constant a rank.
A rank does two things: it selects the order along which the
constant's level slot descends, and it stratifies the constants,
since an antecedent may mention constants of lower rank without
restriction.
Each order is given twice: as a relation of HOL, and as a term of
\rga, which can occur in an antecedent and is to compute the
relation.

The definition of a table comes first, with the guard condition in
words; then the tables that mention no constant of their own rank,
where the conditions reduce to a scan; then two antecedents that
mention their own constant; and last the guard judgment itself, with
its rules.

\begin{defi}[Order package; \isn{sri\_ord}, \isn{sri\_ordv}]
\label{def:package}
An \emph{order package} gives, for each rank $r$ (a number), a closed
well-formed term $R_r$ of \rga, the \emph{comparison term}, together
with a relation $\prec_r$ on numbers in HOL, its \emph{reading}.  The
package is \emph{valued} when each $\prec_r$ is a strict weak order
(irreflexive, transitive, and negatively transitive: if
$a \not\prec_r b$ and $b \not\prec_r c$ then $a \not\prec_r c$), no
number is $\prec_r$-below $0$, and the comparison term computes its
reading: for all numbers $a$, $b$ the term
$R_r \cdot \bar a \cdot \bar b$ has, in \rga's certificate
evaluation, the truth value of $a \prec_r b$.
\end{defi}

The \emph{numeral package} takes for every rank the comparison term
$\ltn$ of the usual order of the numbers; it is valued.  At the
predecessor table the package plays no part, since the antecedent
mentions no constant.

\begin{defi}[Table; \isn{sri\_tab}]
\label{def:table}
A \emph{table} $T = (E, \ar, \lv, \ante)$ over an order package
consists of a set $E$ of constants, and for each constant an arity,
a \emph{rank} $\lv(\kc k)$ and antecedents
$\ante(\kc k, \vec t\,)$, such that the following hold.
\begin{itemize}
\item \emph{Bookkeeping.}  The constants' codes lie above \rga's own
  operator codes; antecedents commute with substitution,
  $\sigma(\ante(\kc k, \vec t\,)) = \ante(\kc k, \sigma\vec t\,)$;
  and $\ante(\kc k, \vec t\,)$ is well-formed in the extended
  language when the slots are.
\item \emph{Guard condition.}  At numeral slots $\vec{\bar n}$, the
  antecedent $\ante(\kc k, \vec{\bar n})$ is \emph{guarded} at the
  rank $\lv(\kc k)$ and the level $n_1$ (the level $0$ for a constant
  of arity $0$):
  $\gdj{\emptyset}{\emptyset}{\lv(\kc k),\,n_1}{\ante(\kc k, \vec{\bar n})}$
  in the sense of the guard judgment, which Definition~\ref{def:gd}
  below gives by its rules.  In short: (a) constants of rank below $\lv(\kc k)$ may be mentioned
  freely; (b) a constant of rank exactly $\lv(\kc k)$ and positive
  arity may be mentioned only applied to a first slot that is
  \emph{low}, which is to say a numeral below $n_1$ in the order
  $\prec_{\lv(\kc k)}$, or a bound variable that a guard literal or
  an equation with a low term has marked; (c) any other mention of a
  table constant must sit in the right disjunct of a disjunction
  whose left disjunct is a literal that is true at the numerals at
  hand: the negation of a comparison or equation of numerals that
  fails, or of an equation $\bar m = y$ with a marked $y$ and
  $m \not\prec_{\lv(\kc k)} n_1$, so that the right disjunct is never
  consulted.
\item \emph{Accessibility condition.}  For each
  constant $\kc k$ of positive arity one of three alternatives holds:
  the order $\prec_{\lv(\kc k)}$ is well-founded; or every antecedent
  of $\kc k$ has the form $\Acc_{R}(t_1) \wedge \psi$, with $R$ the
  comparison term at $\lv(\kc k)$ and $t_1$ the first slot; or the
  antecedents of $\kc k$ at numeral slots mention only constants of
  rank strictly below $\lv(\kc k)$.
\end{itemize}
\end{defi}

\paragraph{Tables without self-mention.}
A constant falls under one of two cases, according to what its
antecedent mentions.  In the first case the antecedent mentions no
table constant, or only constants of lower rank.  Such an antecedent
meets both conditions at once: nothing in it is a mention that the
guard condition restricts, and the accessibility condition holds by
its third alternative.  The antecedents $S\,y = x$,
$\Acc_{\ltv}(d)$ and $\Tr\cdot c$ of this paper are of this kind.
The predecessor table $\Tpd$ has $E = \{\kc{pd}\}$, arity $2$,
rank $0$ and the antecedent $S\,y = x$; by the following proposition
it is a table over every order package.  The proposition states the
whole obligation of someone who sets up a table of this kind.

\begin{prop}[The obligation for a table without self-mention;
\isn{rga.sri\_tab\_scanI}]
\label{prop:scan}
\vp{classical}
Let an order package be given; it need not be valued.  Let $E$ be a
set of constants with arities $\ar$, ranks $\lv$ and an antecedent
function $\ante$ such that, for every $\kc k \in E$ and all slots
$\vec t$ of the length $\ar(\kc k)$:
\begin{enumerate}
\item the code of $\kc k$ is at least $10$, above \rga's operator
  codes;
\item $\sigma(\ante(\kc k, \vec t\,)) = \ante(\kc k, \sigma\vec t\,)$
  for every substitution $\sigma$;
\item $\ante(\kc k, \vec t\,)$ is well-formed in the extended
  language when every $t_i$ is;
\item if every table constant that occurs in the slots $\vec t$ has
  rank below $\lv(\kc k)$, then every table constant that occurs in
  $\ante(\kc k, \vec t\,)$ has rank below $\lv(\kc k)$.
\end{enumerate}
Then $(E, \ar, \lv, \ante)$ is a table over the package.
\end{prop}

Conditions~1 to~3 are routine: the antecedent is a schema in its
slots and is well-formed.  Condition~4 is a scan of the antecedent
for the constants it mentions.  \S\ref{app:s4-scan} proves the
proposition.

\paragraph{A self-mentioning antecedent: the parity table.}
In the second case the antecedent mentions its own constant, or
another constant of the same rank.  The smallest example of this
paper is the \emph{parity table}: one constant $\kc c$ of arity $1$
and rank $0$, over the numeral package, with the antecedent
\begin{equation}\label{eq:anteodd}
  \ante(\kc c, t) \;=\;
  \forall y.\ \neg(y \ltn t) \;\vee\; \neg(S\,y = t) \;\vee\;
  \ri{\kc c}{y}{0=1} .
\end{equation}
Write $F(t)$ for $\ri{\kc c}{t}{0=1}$, ``the antecedent of $\kc c$
at $t$ is absurd''.  The antecedent at $t$ says that $F(y)$ holds at
every $y$ with $S\,y = t$, that is, at the predecessor of $t$ if $t$
has one.  So the antecedent of $\kc c$ at the slot $t$ mentions
$\kc c$ again, at the slot $y$.  The literal $\neg(y \ltn t)$ in
front is a \emph{guard}: it makes the rest of the disjunction matter
only for $y$ below $t$, so that the antecedent at $t$ refers to
$\kc c$ only at slots below $t$.  The Curry
antecedent~\eqref{eq:curry} refers to $\kc c$ at its own slot $t$,
with no guard.  For what the antecedent~\eqref{eq:anteodd} says, the
guard is redundant, since $S\,y = t$ already puts $y$ below $t$.
The guard is there because the guard condition reads the descent off
the syntax, at a comparison literal, and does not infer it from an
equation with a successor; the guard judgment below shows where.  The
table transcribes a clause from the literature on stratified
definitions, with the guard added (\S\ref{sec:related}).

The self-mention of the parity table is negative in effect: $F(t)$
says that the antecedent at $t$ is absurd, and the antecedent at the
successor of $t$ asks $F(t)$.  \lab{derived} At the slot $0$ the host
at this table derives the antecedent, since no successor equals $0$, so rule (E)
turns $F(0)$ into $0=1$.  The antecedent at $1$ gives $F(0)$ and
hence $0=1$, and rule (I) concludes $F(1)$ from no hypothesis
(\isn{rga.sgst\_F0\_bot}, \isn{rga.sgst\_F1}).  Going on in this
way, the host derives $F(\bar n)$ at each odd $n$ and derives $0=1$
from the hypothesis $F(\bar n)$ at each even $n$
(\isn{rga.sgsi\_odd\_F}, \isn{rga.sgsi\_even\_bot}, at the host
with the fixed-point rule; \cref{prop:app-par} covers the host
without it as well).  The name of the table comes from this.  \lab{hol} The data form a table
(\isn{rga.sgst\_tab}): the guard condition holds by the derivation
given with the guard judgment below, and the accessibility condition
by its first alternative, since the order of the numbers is
well-founded.  The parity table returns twice: as the worked instance
of the evaluation in \S\ref{sec:eval}, and in \S\ref{sec:indrule},
where \cref{prop:indrule} states the facts just named with their
converses and adds an induction rule for $\kc c$ as a control.

\paragraph{A second example: the constant $\kc K$.}
The table $\Tl$ of \S\ref{sec:four} has a constant $\kc K$ of arity
$3$ and rank $0$, over the numeral package, whose slots are a level
$u$, a point $x$ and a candidate predecessor $j$.  Its antecedent is
\begin{equation}\label{eq:anteK}
\begin{aligned}
  \ante(\kc K, u, x, j) \;&=\;
    \bigl(\mathrm{tg}(j) \dotminus u = 0\bigr)
    \;\wedge\; \bigl(\forall v.\ \neg(v \ltn u) \,\vee\,
        \Wri{}^{\,v} \cdot \mathrm{cm}(v, j)\bigr)
    \;\wedge\; O(j, x),\\
  \Wri{}^{\,v} \;&\equiv\; \fix\,\bigl(\lambda w.\,\lambda x.\
     \forall v'.\ \neg(v' = v) \,\vee\,
     \forall j.\ \ri{\kc K}{v', x, j}{w \cdot j}\bigr).
\end{aligned}
\end{equation}
Here $\mathrm{tg}$, $\mathrm{cm}$ and $O$ are terms of \rga that
belong to the coding of Buchholz's notation system and mention no
table constant; nothing below depends on what they compute.  What
matters is the middle conjunct.  The antecedent of $\kc K$ at the
level $u$ mentions $\kc K$ again, inside $\Wri{}^{\,v}$, at the level
slot $v'$.  The equation $v' = v$ ties that slot to $v$, and the
literal $\neg(v \ltn u)$ in front is again a guard.  So the
antecedent at level $u$ refers to $\kc K$ only at levels below $u$.

\paragraph{What the second case asks.}
For an antecedent that mentions a constant of its own rank, the user
owes conditions~1 to~3 of \cref{prop:scan} and, in place of
condition~4, two things.  The mention must be at a level that is
visibly lower: a smaller numeral, or a bound variable under a guard
literal that compares it with the constant's own level slot by the
order package's comparison term; this is the guard judgment of
Definition~\ref{def:gd} at numeral slots.  And the descent must end:
the user owes a proof in HOL that the order of the rank is
well-founded, or an antecedent that begins with the conjunct ``my
level is accessible''.  With the conjunct, no fact about the order is
owed when the table is set up; the price is paid at each use of rule
(E), whose second premise, the antecedent, now includes accessibility
of the level at hand, as a function defined by the method of Bove and
Capretta takes a proof of its domain predicate at each
call~\cite{bove05modelling}.
The tables of \S\ref{sec:acc} show both cases: constants whose
antecedents are accessibility atoms of \iga and mention no table
constant ($\Tv$, $\Tbh$), the constant $\kc K$ above ($\Tl$), and
a table that qualifies through the accessibility conjunct ($\Tq$).

\paragraph{The guard judgment.}
The guard condition of Definition~\ref{def:table} is stated through
a judgment on terms, defined by rules.

\begin{defi}[Guarded term; \isn{sri\_gd}]
\label{def:gd}
Fix an order package, a set $E$ of constants with arities and ranks,
a rank $r$ and a number $\beta$, the \emph{level}.  Let $N$ be a set
of bound variables and $M$ a set of \emph{marked} variables.  A term
$a$ is \emph{low} when it is a variable of $M$ or a numeral $\bar n$
with $n \prec_r \beta$.  The judgment $\gdj{N}{M}{r,\beta}{t}$, ``$t$
is \emph{guarded} at the rank $r$ and the level $\beta$'', is defined
inductively by ten rules:
{\small
\begin{gather*}
  \frac{}{\gdj{N}{M}{r,\beta}{x}}\ (\textsc{var})
  \qquad
  \frac{\gdj{N}{M}{r,\beta}{t_1} \ \ \cdots \ \ \gdj{N}{M}{r,\beta}{t_n}
        \qquad f \notin E \ \text{or}\ \lv(f) < r}
       {\gdj{N}{M}{r,\beta}{f(t_1,\ldots,t_n)}}\ (\textsc{op})
  \\[1.2ex]
  \frac{\gdj{N, y}{M}{r,\beta}{b}}
       {\gdj{N}{M}{r,\beta}{\forall y.\, b}}\ (\textsc{all})
  \qquad
  \frac{\gdj{N, y}{M}{r,\beta}{b}}
       {\gdj{N}{M}{r,\beta}{(\lambda y.\, b)\cdot \bar n}}\ (\textsc{inst})
  \qquad
  \frac{\kc j \in E \quad \lv(\kc j) = r \quad \ar(\kc j) > 0 \quad
        a \ \text{low}}
       {\gdj{N}{M}{r,\beta}{\kc j \cdot a}}\ (\textsc{self})
  \\[1.2ex]
  \frac{x \in N \qquad \gdj{N}{M, x}{r,\beta}{t}}
       {\gdj{N}{M}{r,\beta}{\neg R_r(x, \bar\beta) \vee t}}\ (\textsc{lt})
  \qquad
  \frac{n \not\prec_r \beta \ \ \text{or}\ \ \gdj{N}{M}{r,\beta}{t}}
       {\gdj{N}{M}{r,\beta}{\neg R_r(\bar n, \bar\beta) \vee t}}\ (\textsc{lt}_{\mathrm n})
  \\[1.2ex]
  \frac{x \in N \qquad a \ \text{low} \qquad \gdj{N}{M, x}{r,\beta}{t}}
       {\gdj{N}{M}{r,\beta}{\neg(x = a) \vee t}}\ (\textsc{eq})
  \qquad
  \frac{y \in M \qquad m \not\prec_r \beta \ \ \text{or}\ \ \gdj{N}{M}{r,\beta}{t}}
       {\gdj{N}{M}{r,\beta}{\neg(\bar m = y) \vee t}}\ (\textsc{eq}_{\mathrm s})
  \\[1.2ex]
  \frac{m \ne n \ \ \text{or}\ \ \gdj{N}{M}{r,\beta}{t}}
       {\gdj{N}{M}{r,\beta}{\neg(\bar m = \bar n) \vee t}}\ (\textsc{eq}_{\mathrm n})
\end{gather*}}
In (\textsc{op}), $f$ is any term constructor of the extended
language (application, $\lambda$, successor, equality, negation,
disjunction, a constant, and so on), and a variable that $f$ binds
enters neither $N$ nor $M$.  In (\textsc{self}), $\kc j \cdot a$ is
the constant applied to its first argument.  $R_r(x, \bar\beta)$ is
the comparison term $R_r$ applied to $x$ and the numeral of $\beta$.
\end{defi}

\paragraph{Reading the guard judgment.}
The rules (\textsc{var}) and (\textsc{op}) pass through all syntax,
and (\textsc{op}) admits a table constant only when its rank is below
$r$: item (a).  A constant of the rank $r$ itself is admitted by one
rule only, (\textsc{self}), applied to a low first argument: item
(b).  A variable becomes low in two steps: (\textsc{all}) records it
as bound, and then a guard literal $\neg R_r(x, \bar\beta) \vee
\ldots$, by (\textsc{lt}), or an equation with a low term, by
(\textsc{eq}), marks it for the rest of the disjunction.  The three
rules with a numeral in the literal, (\textsc{lt}$_{\mathrm n}$),
(\textsc{eq}$_{\mathrm s}$) and (\textsc{eq}$_{\mathrm n}$), and the
rule (\textsc{inst}) are there so that the judgment survives the
instantiation of a universal by a numeral, as the evaluation of
\S\ref{sec:eval} performs it; when the comparison or equation of
such a literal fails, the literal is true and the right disjunct is
not examined: item (c).  The substitution theorem that states this
closure is \cref{lem:app-gdsubst}.

The antecedent~\eqref{eq:anteodd} of the parity table is guarded at
rank $0$ and every level $\beta$, in three steps
(\isn{rga.sgst\_gd}): (\textsc{all}) binds $y$; (\textsc{lt}) marks
$y$ at the literal $\neg(y \ltn \bar\beta)$; and in the rest of the
disjunction (\textsc{self}) admits $\kc c \cdot y$ at the marked
$y$, while the literal $\neg(S\,y = \bar\beta)$ and the consequent
$0=1$ mention no table constant and pass by (\textsc{var}) and
(\textsc{op}).  The literal $\neg(S\,y = \bar\beta)$ marks nothing:
(\textsc{eq}) asks a variable on the left of the equation and a low
term on its right, and here the left side is a successor and
$\bar\beta$ is not low.  This is why the table carries the guard
literal.  The antecedent~\eqref{eq:anteK} of $\kc K$ is guarded at rank $0$ and
level $u$: (\textsc{all}) binds $v$, (\textsc{lt}) marks $v$ at the
literal $\neg(v \ltn \bar u)$, inside $\Wri{}^{\,v}$ (\textsc{all})
binds $v'$ and (\textsc{eq}) marks $v'$ at the equation with the low
$v$, and (\textsc{self}) then admits $\kc K \cdot v'$; everything
else is (\textsc{var}) and (\textsc{op}).  The Curry
antecedent~\eqref{eq:curry} is not guarded: at the slot $\bar n$ it
contains $\kc c \cdot \bar n$, which only (\textsc{self}) could
admit, and $\bar n$ is not low, since a number is not below itself.
The accessibility condition says why descending through guarded
references ends: because the order is well-founded, as a fact of HOL;
or because each antecedent asks, as a conjunct, that its own level be
accessible, which lets a table qualify with no well-foundedness fact
about its order; or because there is no reference to a constant of
the same rank at all.  For $\kc c$ and for $\kc K$ the first alternative holds, since
the order of the numbers is well-founded.

\paragraph{Two analogies, and their limits.}
The guard condition is a stratification in the sense of the logics of
definitions.  McDowell and Miller~\cite{mcdowell00cut} assign a level
to each predicate symbol and admit a defined atom to the left of an
implication in the body of a clause only at a strictly lower level;
the ranks of a table play a comparable part.  The level slot refines
the stratification from a constant to the instances of the constant.
In that respect the level slot resembles the size index of sized
types~\cite{hughes96proving}, and the step index of step-indexed
models~\cite{appel01indexed}, which guarded
recursion~\cite{nakano00modality} replaces by a modality: a
definition may refer to itself at a smaller index.  The analogies are
limited in three ways.  A host has no type system; the discipline
restricts antecedents and not the bodies of definitions; and the
guard condition is checked at numeral slots only.
\S\ref{sec:related} returns to stratified definitions and to an
inconsistency that is known for one form of them, and
\S\ref{sec:indrule} to the rule on which that inconsistency turns.

\subsection{The host}
\label{sec:host}

\begin{defi}[Host; \isn{sri\_host.sri\_derives}]
\label{def:host}
Let $T$ be a table.  A \emph{step of the host} at $T$ is one of: a
step of \rga; one of the rules of \rga
whose side conditions mention the language, read over the extended
language; number induction at a formula of the extended language;
rule (I); rule (E); or a step of an extra
rule $X$.  Throughout the paper $X$ is the fixed-point rule of
\S\ref{sec:gfix} unless said otherwise.  The paper writes
\[
  \Gamma \hst{T} \varphi
\]
when a proof list of such steps ends in the judgment
$\Gamma \vdash \varphi$.
\end{defi}

The order package and the ranks are not parameters of the step
relation: they enter, as hypotheses of the theorems of
\S\ref{sec:sound}, through the table conditions and the
evaluation.\footnote{In the
mechanization the step relation has five parameters: the constants,
the arities, the antecedents, the extra rule, and a \emph{bound
list}, which is empty in the host as defined here;
\S\ref{sec:bound} introduces the hosts at other bound lists.}

\subsection{Fixed-point induction, with one added clause}
\label{sec:gfix}

The host's extra rule is \iga's rule~\eqref{eq:gfix} read over the
extended language: the body $\Phi$ and the motive $c$ may be formulas
of the extended language.  The positivity grammar is \iga's with one
clause added: a rule-implication
$\ri{\kc k}{\vec t}{b}$ is positive in the recursion variable when
its consequent $b$ is positive and each slot is a \emph{slot term}:
a variable bound inside the body (the point variable or a variable
of an enclosing quantifier of the body), zero, or a successor of a
slot term.  There is no clause for a rule-implication in negative
position.  The recursion variable may therefore occur in the
consequent of a rule-implication and never in its slots.  The added
clause is a condition of strict positivity, in the sense of inductive
types~\cite{coquand90inductively}: the recursion variable may occur
to the right of the rule-implication and never to its left.  This
second strictness, which is not that of rule (I), is confined to the
added clause, since the clauses of \iga's grammar admit the recursion
variable under an even number of negations.  As checked,
the clause reads as follows, where \isn{sgf\_pos}~$k$ says ``positive
in the recursion variable, which has de~Bruijn index $k$'',
\isn{sgf\_slot}~$k$ says ``a slot term in the variables below $k$'',
and $k0.0$ is Isabelle's printing of the table constant:
\isastmt{sgf-pos-ri}
The grammar without the added clause is called the \emph{restricted
grammar}, and the grammar with it the \emph{full grammar}.  The
restricted grammar is \iga's positivity grammar read on the extended
language; the two predicates are proved equal
(\S\ref{app:dec-defs}).

The added clause is what admits \emph{accessibility in
rule-implication form}.  For a constant $\kc k$ of arity $2$, read as
``$y$ is a $\kc k$-predecessor of $x$'' at the slots $x, y$, let
\[
  \Wri{\kc k} \;\equiv\; \fix\,\bigl(\lambda w.\,\lambda x.\,
     \forall y.\ \ri{\kc k}{x, y}{w \cdot y}\bigr),
\]
and write $\Wri{\kc k}(x)$ for $\Wri{\kc k} \cdot x$.
At the predecessor table $\Wri{\kc{pd}}(x)$ unfolds to
$\forall y.\ \ri{\kc{pd}}{x,y}{\Wri{\kc{pd}}(y)}$.  Compare \iga's
$\Acc_R$ of \S\ref{sec:bg}: there the body is
$\forall y.\ \neg R(y,x) \vee w \cdot y$, a disjunction that has a
truth value at $y$ only when $R(y,x)$ has one; here the body is a
rule-implication, whose rules ask for no decision of the antecedent.
$\Wri{\kc k}$ is the accessibility predicate of type theory that the
introduction recalled, with the constant $\kc k$ in the place of the
relation.
The body of $\Wri{\kc{pd}}$ lies in the full grammar by the added
clause and outside the restricted grammar.  The fixed-point rule at
this body is the induction principle ``to prove $c(x)$ for an
accessible $x$, prove $c(i)$ from
$\forall y.\ \ri{\kc{pd}}{i,y}{c(y)}$''.
\S\ref{sec:using} works this example through.  The term
$\Wri{}^{\,v}$ of~\eqref{eq:anteK} has the same shape, with the level
of $\kc K$ fixed to $v$.

\paragraph{The restriction on slots is used.}
The added clause keeps the recursion variable out of the slots.  A
control shows that this restriction cannot simply be removed.  It is
a control of the kind of \cref{prop:strict} in \S\ref{sec:controls}:
every hypothesis of the soundness theorem holds, and one condition of
a rule is dropped, here the condition of the added clause that each
slot is a slot term.  Call the grammar with that condition removed,
and nothing else changed, the \emph{relaxed grammar}
(\isn{sri\_tab.sgfR\_pos\_ri}), and rule (Fix) with the relaxed
grammar in its side condition the \emph{relaxed rule}.

\begin{prop}[A control for the slot restriction;
\isn{rga.sgfr\_contra}, \isn{rga.sgfr\_landed\_sound}]
\label{prop:slotgram}
\vp{parts~1 and~2 classical; part~3 derived, in the hosts with the
relaxed rule}
Take the table of \cref{prop:strict}: at the numeral package, one
constant $\kc c$ of arity one and rank $0$ whose antecedent at a slot
is the slot itself, $\ante(\kc c, t) = t$.  Let
\[
  \Phi \;\equiv\; \lambda w.\,\lambda x.\
     (x = 0) \;\wedge\; \ri{\kc c}{w \cdot 1}{0 = 1},
\]
a body in which the recursion variable is applied in a slot.
\begin{enumerate}
\item $\Phi$ is positive in the relaxed grammar and is not positive
  in the full grammar.
\item The host at the table, with rule (Fix) at the full grammar, is
  sound and does not derive $0=1$ from no hypothesis.
\item The host at the same table whose extra rule is the relaxed rule
  derives $0=1$ from no hypothesis, in seven steps, and so does the
  host whose extra rule admits the steps of both rules.
\end{enumerate}
\end{prop}
\isastmt{sgfr-contra}
In the literal statement of part~3, the arguments of
\isn{sri\_derives} are the set of constants, which has the one
member that Isabelle prints as $10$, the arity function, the
antecedent function, the extra rule (\isn{sri\_tab.sgfR\_gfix}, the relaxed
rule) and the empty bound list; the hypotheses are $\emptyset$ and
the conclusion is $0 = 1$.

\pfidea
Part~1 is read off the two grammars: the slot $w \cdot 1$ is an
application and so no slot term
(\isn{rga.sgfr\_pos\_relaxed}, \isn{rga.sgfr\_not\_pos\_landed}).
Part~2 is \cref{thm:sound} at this table
(\isn{rga.sgfr\_landed\_sound}, \isn{rga.sgfr\_landed\_consistent}).
For part~3 write $W$ for
$\fix\,\Phi$, so that $W \cdot x$ unfolds to
$(x = 0) \wedge \ri{\kc c}{W \cdot 1}{0=1}$, and recall that the
truth values of \rga are the numbers $0$ and $1$.  The host refutes
$W \cdot 1$, because $1 = 0$ is refuted.  A refuted formula is
derivably a number, by \rga's rule that gives $a = 0$ from $\neg a$;
so $W \cdot 1$ is derivably a number, and the slot premise of
rule (I) holds at it.  The antecedent at that slot is the slot
itself, $W \cdot 1$, from which explosion against the refutation
gives $0 = 1$; rule (I) therefore introduces
$\ri{\kc c}{W \cdot 1}{0=1}$, and with $0 = 0$ the host derives
$W \cdot 0$.  Now apply the relaxed rule at the point $0$ with the
motive $c(x) \equiv (x = 1)$.  Its closure premise asks for $c(i)$
from $i\NN$ and the body with the motive in place of the recursion
variable,
$(i = 0) \wedge \ri{\kc c}{(\lambda x.\,c(x)) \cdot 1}{0=1}$.  The
slot is now $(\lambda x.\,c(x)) \cdot 1$, which is $1 = 1$ after one
head step and is derivable; rule (E) gives $0 = 1$, and ex falso gives $c(i)$.  The rule concludes $c(0)$,
which is $0 = 1$.
\S\ref{app:pf-slotgram} gives the seven steps line by line.

\medskip
The mechanism is this.  The closure premise constrains the motive
only where the body holds, so where the fixed point is false the
motive is free; here the fixed point is false at $1$ and the motive
true there.  A slot that applies the recursion variable carries that
difference into an antecedent, to the left of the rule-implication,
where the instance at the fixed point is refuted and the instance at
the motive is derivable.  A slot term cannot do this: it contains no
recursion variable, so the two instances have the same slots.

The control is one body at one table, and what is mechanized is the
grammar with the slot condition removed entirely: \lab{hol} the
derivation of part~3 exists in every host, at a table that has this
constant with this arity and antecedent, whose extra rule contains
the relaxed rule (\isn{sri\_host0.sgfr\_contra\_gen},
\isn{rga.sgfr\_contra\_both}).  \lab{argued} The derivation applies
the relaxed rule once, at the body $\Phi$, so the same seven steps go
through under any narrower relaxation of the slot condition that
still admits $\Phi$; this is not mechanized.  \lab{argued} A slot
that is the recursion variable itself, not applied, does not carry
this mechanism.  There the two instances have as slots the fixed
point $W$ and the abstraction $\lambda x.\,c(x)$, terms of function
kind and not numbers, so the slot premise of rule (I), which the
derivation above obtains at the slot $W \cdot 1$, has no counterpart
at the fixed point.  Whether some other derivation gives $0=1$ there
is not known.  The paper states nothing further about weaker forms of the
condition.

Not every result below uses the added clause.  The Veblen headline of
\S\ref{sec:veblen} and the consistency headline of \S\ref{sec:conIGA}
apply the fixed-point rule only at bodies of the restricted grammar, with
motives that contain rule-implications; among the headline
derivations the added clause is first used in \S\ref{sec:four}.

\subsection{What a host offers and withholds}
\label{sec:offers}

A host at a table offers, in addition to the rules of \iga, exactly this.
\begin{itemize}
\item \emph{A conditional at the table's hypotheses.}  For each
  constant $\kc k$ of the table and slots $\vec t$, the formula
  $\ri{\kc k}{\vec t}{b}$, with rule (I) to introduce it and rule (E),
  modus ponens, to use it (\S\ref{sec:rows}).
\item \emph{Induction on predicates defined with it.}  \iga's
  fixed-point rule, at bodies in which the recursion variable may
  occur in the consequent of a rule-implication
  (\S\ref{sec:gfix}).
\item \emph{Number induction} at every formula of the extended
  language, and \rga's rules at such formulas.
\end{itemize}
What a host withholds follows from the shape of rule (I).  A
user cannot hypothesize an arbitrary formula: only the antecedent
that the table assigns can be discharged.  A user cannot discharge it
at arbitrary slots: rule (I) asks that each slot be derivably a
number in the current context, so that a rule-implication is
introduced about numbers, never about terms that might have no value.
The rule-implication has an introduction rule and an elimination
rule and no rule for its negation, and the evaluation of
\S\ref{sec:eval} has no clause that makes a rule-implication false.
Hence the negation of a rule-implication of a table constant, at any
slots and any consequent, is not derivable from no hypothesis in a
host that is sound for the evaluation
(\isn{sri\_sound.sri\_ri\_not\_refuted}), and by \cref{thm:sound} the
host at a table over a valued order package is such a host.  A host
also has no induction rule over a table constant: a table constant
has rules (I) and (E) only, and \cref{prop:indrule} shows at the
parity table that an induction rule for its constant is not
admissible.

A table is part of the system's definition, so adding a constant is
a design step, with obligations: an arity, a rank and an antecedent
schema, and the conditions of Definition~\ref{def:table}, which for a
table without self-mention are those of \cref{prop:scan}.  The
theorems of \S\ref{sec:sound} then apply when the order package is
valued, which for the numeral package is a theorem and for a package
of one's own is an obligation: the laws of
Definition~\ref{def:package} (a strict weak order with no number
below $0$), and that the comparison term computes the intended
order.

\section{The Host Is Sound, Complete and Consistent}
\label{sec:sound}

This section gives the host its proof-grounded semantics and proves the facts that
make the rest of the paper meaningful: the host is sound for an
evaluation whose certificates are its own proofs, it derives exactly
the truths of that evaluation, and it does not derive $0=1$.  All
statements in this section are classical, theorems of HOL about the
host, unless a derivation is named or a passage is labeled as
argued.

\subsection{The certificate evaluation}
\label{sec:eval}

The evaluation of the host at a table $T$ is \rga's certificate
evaluation of \S\ref{sec:bg}, extended to the constants of $T$ by one
value clause for a rule-implication, and routine clauses for a
constant applied to fewer than its full number of arguments
(\S\ref{sec:rows}).  The evaluation
has a parameter $L$, a relation between ranks and formulas that is
explained below; write $\models_L c$ when $c$ is true in the
evaluation with the parameter $L$.  The value clause is
\begin{equation}\label{eq:clause}
  \frac{\begin{array}{c}
        t_i \text{ has the numeral value } n_i \ \ (1 \le i \le n)
        \qquad
        \text{a proof list of the host ends in }
        \ante(\kc k, \vec{\bar n}) \vdash b\\[0.5ex]
        L\bigl(\lv(\kc k),\, \ante(\kc k, \vec{\bar n})\bigr)
        \ \text{ implies }\ \models_L b
        \end{array}}
       {\models_L \ri{\kc k}{\vec t}{b}}
\end{equation}
In words, $\ri{\kc k}{\vec t}{b}$ is \emph{true} when three things
hold:
\begin{enumerate}
\item each slot $t_i$ has a numeral value $n_i$;
\item a proof of the host certifies $b$ from the antecedent at those
  numerals;
\item if the antecedent instance $\ante(\kc k, \vec{\bar n})$ is true
  \emph{according to $L$}, then $b$ is true.
\end{enumerate}
At the predecessor table the clause reads: $\ri{\kc{pd}}{t,u}{b}$ is
true when $t$ and $u$ have values $m$ and $n$, the host derives $b$
from $S\,\bar n = \bar m$, and $b$ is true if $n + 1 = m$.  There is
no clause that makes a rule-implication false, so a rule-implication
is true or has no value.

Requirement~2 is the certificate: as with the universal quantifier in
\rga and \iga, a rule-implication is not true by requirement~3 alone;
its truth comes with a finite proof.  Requirement~3 is where the
parameter comes in.  The requirement should say ``if the antecedent
instance is true, then $b$ is true'', and the antecedent may itself
contain rule-implications, so truth would occur as a hypothesis in
its own inductive definition, which no inductive definition allows.
The clause therefore reads the truth of an antecedent from the
relation $L$, fixed beforehand, and the evaluation that the theorems
use takes for $L$ one particular relation, the \emph{level
evaluation} $\Lev$, defined by a recursion that consults only what is
lower.

\paragraph{The level evaluation.}
An antecedent instance $\psi$ of rank $r$ is a formula
$\ante(\kc k, \vec{\bar n})$ for a constant $\kc k$ of rank $r$ and
numerals $\vec{\bar n}$; such a pair of a constant and numerals is a
\emph{presentation} of $\psi$, and its level is the first slot $n_1$
($0$ for a constant of arity $0$).  A formula may have several
presentations, so $\psi$ is given a \emph{canonical level}
$\mathrm{lev}_r(\psi)$: the numerically least among those levels of
its presentations at rank $r$ that are $\prec_r$-minimal among them
(if no level is minimal, the least level of a presentation; if
$\psi$ has no presentation at rank $r$, $0$).  Pairs of a rank and a level are
ordered by
\[
  (r', \beta') \lhd (r, \beta)
  \quad\text{when}\quad
  r' < r, \ \ \text{or}\ \ r' = r,\ \beta' \prec_r \beta
  \text{ and } \beta \text{ is in the accessible part of } \prec_r .
\]
Truth at a pair, $\LevT_{(r,\beta)}$, and the level evaluation are
then
\begin{equation}\label{eq:level}
\begin{aligned}
  \LevT_{(r,\beta)}(\psi)
     \ &\text{ iff }\ \psi \text{ is true in the evaluation with the
        parameter } L_{(r,\beta)}, \text{ at the constants of rank at
        most } r,\\
  L_{(r,\beta)}(r', \psi')
     \ &\text{ iff }\
        (r', \mathrm{lev}_{r'}(\psi')) \lhd (r,\beta)
        \ \text{ implies }\
        \LevT_{(r',\,\mathrm{lev}_{r'}(\psi'))}(\psi'),\\
  \Lev(r, \psi) \ &\text{ iff }\ \LevT_{(r,\,\mathrm{lev}_r(\psi))}(\psi).
\end{aligned}
\end{equation}
So truth of $\psi$ at the pair $(r,\beta)$ consults the truth of
other antecedent instances only at pairs below $(r, \beta)$, and
counts an antecedent instance at any other pair as true, which makes
requirement~3 harder to meet, never easier.  The recursion is
well-founded for every order package, with no hypothesis on the
orders $\prec_r$: the ranks are numbers, and the second component of
$\lhd$ descends only from levels in the accessible part of $\prec_r$,
where descent ends by definition.  The \emph{evaluation of the host}
is the evaluation with the parameter $\Lev$ at all constants; write
$\models c$ for truth in it.  At the predecessor table the parameter
is consulted only at the instances $S\,\bar n = \bar m$, which contain
no rule-implication, so there $\Lev$ is plain truth.

\paragraph{A worked instance: the parity table at the slot $3$.}
At the parity table of \S\ref{sec:tables} the parameter does real
work.  The one constant $\kc c$ has rank $0$ and the order is that of
the numbers, so every level is accessible.  Write $A(\bar n)$ for the
antecedent instance $\ante(\kc c, \bar n)$ of~\eqref{eq:anteodd} and
$F(\bar n)$ for $\ri{\kc c}{\bar n}{0=1}$.  The instance $A(\bar n)$
has the one presentation $(\kc c, n)$, so its canonical level is $n$,
and $(0, m) \lhd (0, n)$ exactly when $m < n$.  \lab{argued} The
reading of the clauses that follows is by inspection of the
definitions; the mechanization does not state it step by step.

Is $F(\bar 3)$ true?  Requirement~1 holds, and requirement~2 holds
because the host derives $0=1$ from $A(\bar 3)$, by the derivation of
\S\ref{sec:tables} carried two numerals further.  Requirement~3 asks
that $A(\bar 3)$ be not true according to $\Lev$, that is, not true
at the pair $(0,3)$.  In the universal statement $A(\bar 3)$ every
instance at a numeral $y \ne 2$ is true by one of its two decided
literals, and the instance at $y = 2$ is true exactly when $F(\bar 2)$
is.  So the truth of $A(\bar 3)$ at the pair $(0,3)$ consults
$F(\bar 2)$ with the parameter $L_{(0,3)}$, and requirement~3 for
$F(\bar 2)$ consults that parameter at the one instance $A(\bar 2)$,
whose pair $(0,2)$ is below $(0,3)$: the clause consults truth at the
pair $(0,2)$ and at no other pair.  In the same way the truth of
$A(\bar 2)$ at $(0,2)$ consults $A(\bar 1)$ at $(0,1)$, and that
consults $A(\bar 0)$ at $(0,0)$, where the recursion ends: every
instance of $A(\bar 0)$ is true by the literal $\neg(S\,y = 0)$.
Reading back: $A(\bar 0)$ is true, so $F(\bar 0)$ is not true, since
its requirement~3 would make $0=1$ true; so $A(\bar 1)$ is not true;
so $F(\bar 1)$ is true, requirement~3 holding vacuously; so
$A(\bar 2)$ is true; so $F(\bar 2)$ is not; so $A(\bar 3)$ is not;
and $F(\bar 3)$ is true.  Each universal statement that comes out
true has its certificate as well, since the host derives $A(\bar n)$
at the even numerals (\cref{prop:app-par}).  From the slot $3$ the
evaluation thus consults the antecedent instances at $2$, $1$ and
$0$, each at its own level.  The guard literal $\neg(y \ltn t)$ is
what the guard judgment sees of this descent; an antecedent instance
at a pair that is not below the pair at hand would not be consulted
at all, and would be counted as true.  \lab{hol} The outcome agrees
with the theorems below: $\models F(\bar n)$ exactly when $n$ is
odd, by part~2 of \cref{thm:sound} and part~2 of
\cref{prop:indrule}.

The table conditions do not enter these definitions.  They enter the
soundness proof, through \cref{lem:lvldown} below.

\paragraph{The shape of a slash.}
The certificate evaluation has the shape of the slash of Kleene and
Aczel~\cite{kleene62disjunction,aczel68saturated}, in the
presentation of Troelstra~\cite[Ch.~III, \S 1]{troelstra73metamathematical}.
The clauses of the evaluation for the universal quantifier and for
the rule-implication ask, besides truth, a derivation in the system
itself, as the clause of an Aczel-style slash for the conditional
asks a derivation of the conditional besides the preservation of
truth.  The value clause~\eqref{eq:clause} differs from that clause
in three respects.  The value clause asks a derivation of the
judgment $\ante(\kc k, \vec{\bar n}) \vdash b$ and not of a formula
$A \to B$, since the base system has no deduction theorem at a
hypothesis that it does not decide.  The truth of the antecedent is
read from the level evaluation and not from the relation that is
being defined.  And the antecedent is fixed by a
table and is not an arbitrary formula.  A slash is defined by
recursion on the logical complexity of formulas, over a fixed theory.
Here the language is type-free with fixed points, and an antecedent
may itself contain rule-implications, so the evaluation is not
defined by recursion on formulas.  It is an inductive definition, as
\rga's evaluation is, whose parameter is fixed beforehand by the level
evaluation, a well-founded recursion on pairs of a rank and a level;
the table conditions and the valued package are what the soundness
proof below uses.  \S\ref{sec:related} places the evaluation among its
precedents.

\subsection{Soundness, completeness and consistency}

\begin{thm}[Soundness and consistency of the host;
\isn{rga.sgf\_sound}, \isn{sgf\_hostv.sgf\_true\_iff}]
\label{thm:sound}
\vp{classical}
Let $T$ be a table over a valued order package.
\begin{enumerate}
\item \emph{Soundness.}  Every judgment $\Gamma \vdash c$ of a valid
  proof list of the host at $T$, with
  $\Gamma$ well-formed in the extended language, holds in the
  evaluation: every substitution of well-formed terms that makes the
  members of $\Gamma$ true makes $c$ true.
\item \emph{Sound and complete from no hypothesis.}  For every $c$
  well-formed in the extended language, $\emptyset \hst{T} c$ if and
  only if $\models c$.
\item \emph{Consistency.}  $\emptyset \nhst{T} 0 = 1$.
\end{enumerate}
\end{thm}

\Cref{rem:bound} extends part~3 to the hosts with a bound list.
Each of the theorem's three hypotheses, the guard condition and the
accessibility condition of a table and the valuedness of the package,
has a control of its own, a choice of data at which that hypothesis
alone fails and $0=1$ is derived; \S\ref{sec:controls} lists the
three, with the three further controls of the paper.

The proof of part~1 is a rule induction, and its one new idea is in
the case of rule (E).  That case uses the converse of a simple
fact.  The simple fact, \emph{level-up}, holds at every host: if
$\Lev(r, \psi)$ then $\models \psi$, because the evaluation is
antitone in its parameter and monotone in the set of admitted
constants, and $\LevT$ at any pair is the evaluation at a larger
parameter and fewer constants.  The converse is where the table
conditions and the valued package are used.

\begin{lem}[Level-down; \isn{sri\_hostv.sri\_lvl\_down}]
\label{lem:lvldown}
\vp{classical}
Let $T$ be a table over a valued order package, $\kc k$ a constant of
$T$ and $\vec{\bar n}$ numerals.  If
$\models \ante(\kc k, \vec{\bar n})$, then
$\Lev\bigl(\lv(\kc k), \ante(\kc k, \vec{\bar n})\bigr)$.
\end{lem}

\pfsketch
Let $\psi = \ante(\kc k, \vec{\bar n})$, $r = \lv(\kc k)$ and
$\beta = \mathrm{lev}_r(\psi)$, and choose a presentation
$\psi = \ante(\kc k_0, \vec{\bar m})$ at rank $r$ whose level is
$\beta$.  By the guard condition at that presentation, $\psi$ is
guarded at $(r, \beta)$ (Definition~\ref{def:gd}).  A lemma proved by
induction on the evaluation says that a guarded term keeps its value
when the evaluation is restricted to the constants of rank at most
$r$ and the parameter $\Lev$ is replaced by $L_{(r,\beta)}$, provided
that $L_{(r,\beta)}$ implies $\Lev$ at the antecedent instances that
a guarded term can reach: those of constants of rank below $r$, and
those of constants of rank $r$ at a level $\beta' \prec_r \beta$.  The guard
literals are what confines the term to such instances; at a true
literal the restricted evaluation takes the left disjunct, and this
uses that the comparison term has the truth value of its reading.

By~\eqref{eq:level} the proviso holds at an instance $\psi'$ whose
pair lies below $(r, \beta)$, so it remains to see that the pair of
each such instance does.  For a lower rank this is immediate.  For the
rank $r$ at a level $\beta' \prec_r \beta$, the accessibility
condition at $\kc k_0$ enters, by cases on its three alternatives.
A constant of arity $0$ has the level $0$, which is accessible
because nothing is below $0$; let $\kc k_0$ have positive arity.
(i) If $\prec_r$ is well-founded, $\beta$ is in its accessible part.
(ii) If $\psi$ has the form $\Acc_{R_r}(\bar\beta) \wedge \ldots$,
then the conjunct $\Acc_{R_r}(\bar\beta)$ is true in the evaluation,
and a true accessibility atom of a comparison term that computes its
reading puts $\beta$ in the accessible part of $\prec_r$.  In both
cases $\beta'$ is accessible too, so the canonical level of $\psi'$
is $\prec_r$-minimal among the levels of its presentations; hence
$\beta' \not\prec_r \mathrm{lev}_r(\psi')$, and negative transitivity
gives $\mathrm{lev}_r(\psi') \prec_r \beta$.  (iii) If $\psi$ mentions
only constants of rank below $r$, then $\psi$ is guarded at the level
$0$, nothing is $\prec_r$-below $0$, and no instance of rank $r$ is
reached.  In every case the restricted evaluation makes $\psi$ true,
which is $\LevT_{(r,\beta)}(\psi)$, that is, $\Lev(r, \psi)$.
\S\ref{app:pf-lvldown} gives the proof in full.

\pfsketch[ of \cref{thm:sound}]
Say that a judgment $\Gamma \vdash c$ \emph{holds} when every
substitution $\sigma$ of well-formed terms that makes the members of
$\Gamma$ true makes $\sigma c$ true.  Part~1 says that every judgment
of a valid proof list holds, and is proved by induction along the
list, with one case for each kind of step.  The cases of \rga's rules
are \rga's soundness cases for its certificate-parametric
evaluation~\cite{iga-paper}, ported to the extended language, and the
case of the fixed-point rule is \iga's, with the motive now a formula
of the extended language.  The two new cases are these.

\emph{Rule (I).}  Let $\sigma$ make $\Gamma$ true.  The slot premises
hold, so each $\sigma t_i$ has a value $n_i$: requirement~1.  For the
certificate, apply $\sigma$ to the derivation of the third premise.
The hypotheses $\sigma\Gamma$ are true, hence derivable from no
hypothesis by \cref{thm:complete} below, and are cut; and each $\sigma t_i$ is provably equal to $\bar n_i$, again by
\cref{thm:complete}, so the remaining
hypothesis $\ante(\kc k, \sigma\vec t\,)$ may be replaced by
$\ante(\kc k, \vec{\bar n})$.  The result is a host proof of
$\sigma b$ from $\ante(\kc k, \vec{\bar n})$: requirement~2.  For
requirement~3, assume $\Lev(\lv(\kc k), \ante(\kc k, \vec{\bar n}))$.
By level-up the antecedent instance is true, so $\sigma$ makes
$\ante(\kc k, \vec t\,), \Gamma$ true, and the induction hypothesis
for the third premise makes $\sigma b$ true.

\emph{Rule (E).}  Let $\sigma$ make $\Gamma$ true.  By the induction
hypothesis $\ri{\kc k}{\sigma\vec t}{\sigma b}$ is true and
$\ante(\kc k, \sigma\vec t\,)$ is true.  Reading the value
clause~\eqref{eq:clause} backward, the slots have values $n_i$, and
$\Lev(\lv(\kc k), \ante(\kc k, \vec{\bar n}))$ implies that
$\sigma b$ is true.  The antecedent instance
$\ante(\kc k, \vec{\bar n})$ is true, since the slots have these
values.  By \cref{lem:lvldown} it is then true according to $\Lev$,
and $\sigma b$ is true.  This is the only place where the guard condition, the accessibility
condition and the valuedness of the package enter: the case of rule (I)
uses none of them.  The bookkeeping conditions are used in both cases.

Part~2 is part~1 at the empty context together with
\cref{thm:complete}.  For part~3, $0 = 1$ is not true in the
evaluation.
\S\ref{app:pf-sound} gives the proof, with the rule cases treated by groups of rules; \S\ref{app:pf-sound-not} lists what it does not transcribe.
The invariant of the induction in the case of the fixed-point rule
is displayed in the proof of \cref{lem:app-gind}.

\medskip
The two halves of part~2 have different standing.  The proof of the
half ``true implies derivable'' uses the bookkeeping conditions of a
table and neither the guard condition, nor the accessibility
condition, nor a valued package, and the half holds whatever relation
$L$ the evaluation uses and whatever extra rule the host has.

\begin{thm}[Completeness for the evaluation;
\isn{sri\_host0.sri\_complete\_open}]
\label{thm:complete}
\vp{classical}
At every host, for every relation $L$ in
the place of the level evaluation and every set of admitted
constants, a term that is well-formed in the extended language and
true in the evaluation is derivable from no hypothesis.
\end{thm}
\isastmt{sri-complete-open}
In this literal statement, the second hypothesis says that $c$ has
the value true in the evaluation with the parameter $L$, the admitted
constants $\mathit{Kp}$ and $s$ steps, and $\vdash$ is the host's
entailment.

\pfidea
The evaluation's truths carry their own evidence: each clause of the
evaluation is matched by a rule of the host, and at a universal or a
rule-implication the clause already contains a host proof.  The proof
is in \S\ref{app:pf-cmp}; the congruence facts that the soundness
proof takes from it are in \S\ref{app:pf-vcr}.

\medskip
So completeness is built into the certificate evaluation, and
soundness is the whole content: given completeness, soundness from
no hypothesis is the statement that the host derives exactly the
truths.  The evaluation shares this
division of labor with a slash whose clauses carry derivability
conjuncts: there too the half ``true implies derivable'' is built in,
and soundness is the content.

\begin{cor}[Disjunction, witness and read-back properties;
\isn{sgf\_hostv.sgf\_disj\_prop}, \isn{sgf\_hostv.sgf\_not\_all\_witness}, \isn{sgf\_hostv.sgf\_ri\_iff}]
\label{cor:props}
\vp{classical}
Let $T$ be a table over a valued order package.
\begin{enumerate}
\item If $\emptyset \hst{T} a \vee b$ then $\emptyset \hst{T} a$ or
  $\emptyset \hst{T} b$.
\item If $\emptyset \hst{T} \neg \forall y.\,u(y)$ then
  $\emptyset \hst{T} \neg u(\bar n)$ for some $n$.
\item A closed rule-implication is derivable exactly when its rule is: for a constant $\kc k \in E$ and $\ar(\kc k)$ numerals $\vec{\bar n}$,
  \begin{equation}\label{eq:ri-iff}
  \emptyset \hst{T} \ri{\kc k}{\vec{\bar n}}{b}
  \quad\text{if and only if}\quad
  \ante(\kc k, \vec{\bar n}) \hst{T} b .
  \end{equation}
\end{enumerate}
\end{cor}

Part~1 combines \cref{thm:sound} with \cref{thm:complete}: the true disjunct is derivable.  Part~2 takes the refutation certificate out of the value clause that \cref{thm:sound} supplies.  In part~3 the direction from left to right likewise takes the certificate out of the value clause, and the other direction is rule (I) at numerals, with no appeal to the evaluation.  The proofs are in \S\ref{app:pf-props}.  Equation~\eqref{eq:ri-iff} is the precise
sense in which a rule-implication ``packages an inference as a
formula''.  At the predecessor table it says that the host derives
$\ri{\kc{pd}}{\bar 3, \bar 2}{b}$ exactly when it derives $b$ from
$S\,\bar 2 = \bar 3$.  Parts~1 and~2 are the classical applications
of a slash~\cite[Ch.~III, \S 1]{troelstra73metamathematical}.  A
reader from programming languages knows properties of this kind as
canonicity: a derivable closed disjunction comes with a derivable
disjunct, and a derivable refutation of a universal comes with a
numeral witness.  The comparison is limited: here the two properties
are corollaries of soundness for judgments from no hypothesis, and
they are not obtained by running a term to a canonical form.

\subsection{The empty table, and \iga inside every host}

\begin{thm}[The empty table is \iga; \isn{rga.sgv\_empty\_step},
\isn{rga.sgv\_iga\_incl\_tab}]
\label{thm:empty}
\vp{classical}
At the empty set of constants, for every arity and antecedent
function, the step relation of the host
equals \iga's step relation; hence
$\Gamma \hst{\emptyset} c$ if and only if $\Gamma \igad c$.  At every
table $T$, $\Gamma \igad c$ implies
$\Gamma \hst{T} c$.
\end{thm}

So the host is a family of systems that starts at \iga and contains
it throughout, and every separation of \S\ref{sec:acc} and
\S\ref{sec:conIGA} can be read in two ways: as ``the host at $T$ derives a sentence that \iga
does not'', or as a statement about two tables of one schema, the
empty one and $T$.  \S\ref{app:s4-empty} gives the proof.

\subsection{Proof-grounded}
\label{sec:pg}

The series calls a system proof-grounded when it is sound and
complete for its certificate evaluation with its own proofs as the
certificates~\cite{coind-paper,iga-paper}.  For a host the
mechanization packages this, together with decidability of proofs, as
one predicate, in the form ``derives from no hypothesis exactly the
well-formed formulas, open or closed, true in the evaluation''.

\begin{defi}[Proof-grounded host; \isn{rga.sgm\_pg}]
\label{def:pg}
The host at a table $T$ with extra rule $X$ is \emph{proof-grounded}
when the function that checks one step of its proof lists is
primitive recursive, and for every $c$ well-formed in the extended
language, $c$ is derivable from no hypothesis
if and only if $c$ is true in the host's certificate evaluation.
\end{defi}

By \cref{thm:complete} only the ``only if'' half of the equivalence
has content.  The definition is stated for any extra rule $X$, and
what it asks of $X$ is soundness: given a primitive recursive step
check and a valued order package, the predicate holds exactly when
the host with the rule $X$ is sound (\cref{lem:s4-pgiff}).  Over a
valued order package a host that
satisfies Definition~\ref{def:pg} is thus sound and complete for its
certificate evaluation, which is the series' notion, and has
decidable proofs in addition.  A table has \emph{primitive recursive
coders} when membership in $E$, the arity, and the antecedent as a
function of the slots are primitive recursive on codes; every finite
table has them.  The coders are what makes the step check primitive
recursive.

\begin{thm}[Hosts are proof-grounded;
\isn{sri\_tab\_rev.sgm\_gfix\_pg}, \isn{rga.sgd\_P0\_pg}]
\label{thm:pg}
\vp{classical}
The host with the fixed-point rule is proof-grounded, in the sense of
Definition~\ref{def:pg}, at every table with primitive recursive
coders over a valued order package.  In
particular the host at the consolidated table $\Tc$ of
\S\ref{sec:table} is proof-grounded.
\end{thm}

\pfidea
The step check is primitive recursive because the coders are and the
extended positivity grammar is decided by a structural recursion;
given that, the equivalence of Definition~\ref{def:pg} holds by
\cref{thm:sound} for one direction and \cref{thm:complete} for the
other.  \S\ref{app:s4-pg} gives the predicate as mechanized and the
proof.

\medskip

\begin{prop}[Enumerable theorems, no bivalence;
\isn{sri\_tab\_re.sgm\_gfix\_thms\_re},
\isn{sri\_tab\_rev.sgm\_gfix\_halting\_undecided}]
\label{prop:re}
\vp{classical}
For each $x$ let $\Hlt x$ be the universal sentence ``program $x$ on
input $x$ never halts'' of the \emph{halting
family}~\cite{iga-paper}.
\begin{enumerate}
\item At a table with primitive recursive coders, the theorems of the
  host with the fixed-point rule are computably enumerable.
\item At such a table over a valued order package, there is a
  non-halting $x$ such that the host derives neither $\Hlt x$ nor
  $\neg \Hlt x$, and a non-halting $x$ such that the host does not
  derive that $\Hlt x$ is decided.
\item At such a table over a valued order package, in particular at
  $\Tc$, the rule ``from $\forall y.\,(u \cdot y)\BB$ infer
  $(\forall y.\,u \cdot y)\BB$'' is not admissible: at the empty
  context and at the halting family of some $x$ the host derives the
  premise and not the conclusion.
\end{enumerate}
\end{prop}

Over a valued order package the truths of the evaluation are then
computably enumerable too, since they are the theorems
(\cref{thm:pg}).  This is the one
sense in which the paper calls this semantics computable: an
enumeration of proofs lists the truths.  Nothing here makes truth
decidable, and parts~2 and~3 show that the host does not behave as if
it were: it has no bivalence.  \S\ref{app:s4-re} gives the proofs of
the three parts.

\subsection{Each hypothesis is used: the controls}
\label{sec:controls}

\Cref{thm:sound} has three kinds of hypothesis: the guard condition,
the accessibility condition, and the valuedness of the order package.
A natural question is whether each is used, or whether the rules are
safe on their own.  A \emph{control} here
is a choice of constants, arities, antecedents and an order package
at which exactly one hypothesis fails and the rules derive $0=1$.
There are three such controls, one per hypothesis
(\cref{thm:controls}); the first two are the examples of
\S\ref{sec:wrong}.  A fourth control, of another kind, is for the
slot premises of rule (I) (\cref{prop:strict}).  A fifth, of a third
kind, adds an induction rule for a table constant at a table that
meets every condition (\S\ref{sec:indrule}, \cref{prop:indrule}).
A sixth control, of the kind of the fourth, stands with the grammar
of the fixed-point rule in \S\ref{sec:gfix}: there one condition of
the added grammar clause is removed (\cref{prop:slotgram}).

Where a table condition fails there is, by definition, no host.  But
the rules of Definition~\ref{def:host} make sense for arbitrary
constants, arities and antecedents: the order package and the ranks
are not parameters of the step relation (\S\ref{sec:host}).  Call the
step relation stated in this way, with no table condition assumed,
the \emph{bare rules}; at every host the bare rules are the host's
step relation.  The bare rules are a relation of HOL with no
semantics attached.  The derivations below are derivations in the
bare rules, with no extra rule.

\begin{thm}[The controls; \isn{rga.sct\_gd\_curry},
\isn{rga.sca\_yablo}]
\label{thm:controls}
\vp{classical; derivations in the bare rules}
Each hypothesis of \cref{thm:sound} has a control at which it
alone fails and $0=1$ is derived from no hypothesis.
\begin{enumerate}
\item \emph{The guard condition}, at the numeral package.  Take one
  constant $\kc c$ of arity one whose antecedent at the slot $t$ is
  $\ri{\kc c}{t}{0=1}$, the antecedent~\eqref{eq:curry}.  Every table condition holds except the guard
  condition, and the bare rules derive $0=1$ in five steps.
\item \emph{The accessibility condition}, at a valued package whose
  order is not well-founded.  Take one constant $\kc c$ of arity one
  and rank $0$ whose antecedent at the slot $t$ is
  \[
     \forall y.\ \neg Q(y,t) \;\vee\; y = 0 \;\vee\; \ri{\kc c}{y}{0=1},
  \]
  the antecedent~\eqref{eq:yablo}, where $Q$ is the comparison term of an order package that is valued
  (Definition~\ref{def:package}) but whose order is not well-founded:
  $0$ is below every positive number, and the positive numbers are in
  reverse order.  Every table condition except accessibility holds,
  and accessibility fails, so these data form no table.  The bare
  rules derive $0=1$, by a finite argument in the style of Yablo's
  paradox~\cite{yablo93paradox} (\S\ref{sec:wrong}).
\item \emph{The valued-package hypothesis}, at a genuine table.  With
  the same constant, arity, antecedent and comparison term $Q$, and
  the usual order of the numbers as the reading of $Q$, an order that
  $Q$ does not compute, the data form a table whose host, taken with
  no extra rule, derives $0=1$.  By \cref{thm:sound} this package
  is therefore not valued.
\end{enumerate}
\end{thm}

The first control is Curry's paradox, with the derivation of
\S\ref{sec:wrong}.  The
second control guards its self-mention properly: the guard literal
$\neg Q(y,t)$ confines the inner constant to slots below $t$, and the
guard condition holds, for every reading of $Q$.  What fails is that
``below'' never ends: along the positive
numbers in reverse order every positive number has positive numbers
below it.  The derivation is finite all the same.  The third control reuses the second with the
reading changed to an order that is well-founded, so that the
accessibility condition holds through its first alternative and the
table predicate is satisfied; what is lost is the agreement
between the comparison term and its reading, and valuedness is what
ties the order that the accessibility condition names to the order
that the comparison term computes.  Appendix~\ref{app:pf-ctl} gives the data of the three
controls, the proofs that each fails one hypothesis, and the
derivations line by line.

Each control is one example at one choice of data.  The three
controls show that neither the guard condition nor the accessibility
condition can be dropped from the table conditions that
\cref{thm:sound} assumes, and that the table predicate alone does not
give consistency: the theorem uses the package's value fact as well,
which is why the paper states soundness and consistency ``at every
table over a valued order package'' wherever it states them.

The slot premises of rule (I), the premises $t_i\NN$ that give the
rule-implication the word \emph{strict}, are premises of a rule and
not hypotheses of \cref{thm:sound}, so no control in the sense above
can test them.  They have a control of their own, of another kind:
every hypothesis of \cref{thm:sound} holds, and one premise of a rule
is removed.

\begin{prop}[A control for the slot premises; \isn{rga.scs\_curry},
\isn{rga.scs\_consistent}]
\label{prop:strict}
\vp{classical; derivations in the rules without the slot premises}
At the numeral package, take one constant $\kc c$ of arity one and
rank $0$ whose antecedent at a slot is the slot itself,
$\ante(\kc c, t) = t$.
\begin{enumerate}
\item These data form a table: the guard condition inspects an
antecedent only at numeral slots, where this antecedent is a numeral;
the accessibility condition holds by its third alternative, since the
antecedent at a numeral slot mentions no constant; and the bookkeeping conditions hold because the
antecedent is the slot itself.  The host at the table, taken with no extra rule, is sound
  and does not derive $0=1$ from no hypothesis.
\item The rules of that host with the slot premises removed from
  rule (I), and nothing else changed, derive $0=1$ from no
  hypothesis, in eight steps, with Curry's fixed point in the slot.
\end{enumerate}
\end{prop}

Curry's fixed point is a term $Y$ that reduces, in two head steps, to
its own rule-implication $\ri{\kc c}{Y}{0=1}$.  Placed in the slot,
$Y$ is its own antecedent, and the derivation is that of the first
control with conversion steps between $Y$ and
$\ri{\kc c}{Y}{0=1}$: from the hypothesis $Y$, rule (E) gives $0=1$;
rule (I) without its slot premise discharges the hypothesis; and
rule (E) applies once more.  \lab{hol} The host itself, with the slot premise, does not derive that
$Y$ is a number, nor the rule-implication at $Y$, from no hypothesis;
\lab{derived} from the hypothesis $Y\NN$ it derives $0=1$
(\isn{rga.scs\_Y\_not\_N}, \isn{rga.scs\_C\_not\_derivable},
\isn{rga.scs\_conditional}).  The table of the fourth control is
chosen for the argument and is not a table one would set up: at a
numeral slot its antecedent is a numeral and not a formula, and the guard condition inspects the antecedent at no other slots.  The control shows that at this
table the slot premises cannot simply be dropped.
\S\ref{app:pf-strict} gives the derivation line by line and the proofs of
the companion facts.

For someone who sets up a table, each control is one misstep.  The
first control is an antecedent that mentions its own
constant at its own level, with no guard.  The second control is a
guard along an order that is not well-founded, without the
accessibility conjunct.  The third control is a reading of the
comparison term, asserted when the table is set up, that the term
does not compute.  The fourth control is a rule (I) that discharges
at any slot, and not only at slots that are derivably numbers; the
slot there is a fixed point that the host does not derive to be a
number.  The fifth control, in the next subsection, is a rule added
by analogy: an induction rule for a table constant, as if the
constant were defined by a least fixed point.  The sixth control
(\cref{prop:slotgram}) is a misstep of another party, the designer
of the fixed-point grammar and not of a table: a body that applies
its recursion variable inside a slot.

\subsection{A control that adds a rule: induction over a table constant}
\label{sec:indrule}

The four controls above drop something: a hypothesis of
\cref{thm:sound}, or a premise of a rule; so does the control of
\cref{prop:slotgram}, which drops a condition of the grammar.  A
fifth control, of another kind, drops nothing.  At a table over a valued order package,
where every hypothesis of \cref{thm:sound} holds, a rule is
\emph{added}: an induction rule for a table constant.  The control
answers a question that the literature on stratified definitions
raises (\S\ref{sec:related}): a host combines a stratification of
instances with induction, and Guermond and Nadathur show by a
counterexample that stratifying the instances of an inductively
defined predicate makes one logic of definitions
inconsistent~\cite[\S 3]{guermond25ground}.  The parity table below
transcribes the inductive clause of their counterexample as table
data, and the control isolates the step that a host does not have.

The table is the parity table of \S\ref{sec:tables}, with its
antecedent $A(t) = \ante(\kc c, t)$ of~\eqref{eq:anteodd} and
$F(t) = \ri{\kc c}{t}{0=1}$.  Its two hosts are the host with no
extra rule and the host with the fixed-point rule.  For a formula $M$
with one distinguished variable, the \emph{motive}, write $M(t)$ for
its instance at a term $t$, and let
\[
  A_M(t) \;\equiv\; \forall y.\ \neg(y \ltn t) \;\vee\;
  \neg(S\,y = t) \;\vee\; M(y)
\]
be the antecedent of the table with $M(y)$ in the place of $F(y)$;
with $F$ as the motive, $A_M(t)$ is $A(t)$
(\isn{rga.sgsi\_ante\_inst}).  The added rule is
\[
  \frac{\Gamma \ent \ri{\kc c}{t}{0=1} \qquad \Gamma \ent t\NN \qquad
        x\NN,\ \neg A_M(x) \ent M(x)}
       {\Gamma \ent M(t)}
\]
for every motive $M$ that is well-formed in the extended language and
has no free variable but the distinguished one.  The third premise,
the \emph{closure premise}, has a variable $x$ and no hypotheses
besides the two shown.  The rule is the induction principle that $F$
would have if $F$ were the least predicate closed under its
clause.\footnote{The rule transcribes, for this one constant, the
induction rule of the logic of Guermond and
Nadathur~\cite{guermond25ground} at the clause of their
counterexample (\S\ref{sec:related}), and it is not their rule: it is
an elimination rule where theirs is a left rule, it carries the
number premises $t\NN$ and $x\NN$, and the body of their clause, an
existential whose matrix is an equation and an implication to
falsity, appears as the hosts' negation
$\neg A_M(x)$, which also contains the guard literal.  That the two
forms say the same is an identification by inspection, and nothing is
shown about their logic (\S\ref{app:pf-ind-not}).}
The \emph{extended hosts} are the two hosts of the table with this
rule added to their extra rule; they keep rules (I) and (E) for
$\kc c$.

\begin{prop}[An induction rule for a table constant;
\isn{rga.sgsi\_ext\_bot}, \isn{rga.sgsi\_not\_admissible\_gfix}]
\label{prop:indrule}
At the parity table, for each of its two hosts, taken at the empty
bound list:
\begin{enumerate}
\item \vp{classical} The data form a table over the numeral package,
  which is valued; the host is sound for its evaluation and does not
  derive $0=1$ from no hypothesis.
\item \vp{classical; the derivations are derived in the host, one for
  each numeral} For every $n$, the host derives $F(\bar n)$ from no
  hypothesis exactly when $n$ is odd, and it derives $0=1$ from the
  hypothesis $F(\bar n)$ exactly when $n$ is even.
\item \vp{derived, in the extended host} The extended host derives
  $0=1$ from no hypothesis.  One derivation applies, of the rules for
  $\kc c$, rule (I) once, rule (E) once and the added rule once; a
  second applies rule (I) once and the added rule twice, and has no
  step of rule (E).
\item \vp{the four derivations derived in the host; the
  non-derivability classical} The added rule is not admissible in the
  host.  At $t = 1$ and the motive $\neg(x = 1)$ the host derives the
  three premises of the rule, $F(1)$, $1\NN$ and
  $x\NN,\ \neg A_M(x) \vdash \neg(x = 1)$; it derives
  $\neg\neg(1 = 1)$; and it does not derive the conclusion
  $\neg(1 = 1)$ of the rule.
\end{enumerate}
\end{prop}

Part~1 is \cref{thm:sound} at this table (\isn{rga.sgst\_tab},
\isn{rga.sgst\_consistent}, \isn{rga.sgst\_consistent\_gfix}).  In
part~2 the halves ``when'' are the derivations of \S\ref{sec:tables},
one for each numeral, and the halves ``only when'' use the
consistency of part~1 (\isn{rga.sgsi\_F\_set\_odd},
\isn{rga.sgsi\_bot\_iff\_even}, with twins at the host without the
fixed-point rule).  The first derivation of part~3 takes $F(1)$ from
\S\ref{sec:tables}, with its step of rule (I) at the slot $1$ and its
step of rule (E) at the slot $0$, and applies the added rule once, at
$t = 1$ with the motive ``$x$ is not $1$'': the conclusion is
$\neg(1 = 1)$, and explosion gives $0=1$.  The closure premise at
this motive is derived in every host, without the added rule
(\isn{sri\_host.sgsi\_closure}).  In the second derivation
(\isn{rga.sgsi\_ext\_bot\_noE}) a further application of the added
rule, at $t = 0$ with the motive ``$x$ is not $0$'', takes the place
of the step of rule (E).  So the contradiction does not rest on the
two rules for $\kc c$ working together with the added rule: rule (I)
and the added rule give it.  The second derivation is a derivation in
the extended hosts, which have rule (E); that it takes no step of
that rule is checked on the mechanized proof
(Appendix~\ref{app:mech}), and no host without rule (E) is built.
Part~4 is \isn{rga.sgsi\_not\_admissible\_gfix} and its twin; its last
clause uses the consistency of part~1 once more.

Parts~2 and~4 together say what the host makes of the parity table
and why the added rule goes wrong there.  \lab{hol} Read as an
equation for a predicate $Q$ on the natural numbers, ``$Q(n)$ exactly
when not every $y < n$ with $y + 1 = n$ satisfies $Q(y)$'', the
clause has the odd numbers as its only solution; its right-hand side
is antitone in $Q$; and the predicate ``$n$ is not $1$'' is closed
under the right-hand side without containing the odd number $1$
(\isn{sgsi\_unfold\_unique}, \isn{sgsi\_B\_antitone},
\isn{sgsi\_prefix\_not1}; these are facts about predicates in HOL,
and that the equation renders the antecedent is an identification by
inspection).  \lab{argued} The solution that the host derives is thus
no least fixed point, and an induction rule, which says that every
predicate closed under the clause contains the solution, is false of
it.  The division of labor in a host follows this line.  Negative
self-reference is admitted at table constants, under the guard, and
a table constant has rules (I) and (E) only; induction belongs to the
fixed-point rule, whose bodies are positive in the recursion variable
(\S\ref{sec:gfix}).

The control is one rule at one table.  \lab{argued} Nothing in its
derivations is particular to parity.  With the consequent $0=1$, an
antecedent that mentions its own constant positively makes the clause
antitone in the constant, and derivations of the same shape with the
same motive give $0=1$ under a rule of this shape at the table whose
antecedent at $t$ is $\forall y.\ \neg (y \ltn t) \vee F(y)$, where
the closure premise uses the guard literal in place of the successor
literal; this is not mechanized.  \lab{hol} The development does not show
a rule of this shape sound or admissible at any table, and whether
one is admissible at the parity table's variant with the self-mention
under a negation, which is a table with consistent hosts as well
(\isn{rga.sgsi\_ntab}, \isn{rga.sgsi\_nconsistent}), is open.
Appendix~\ref{app:pf-indrule} gives the rule's row, the derivations
line by line, the proof of part~4 and the list of what is not shown
(\S\ref{app:pf-ind-not}).

\section{Working in a Host: Induction along a Table Constant}
\label{sec:using}

This section is written for someone who wants to \emph{use} a host:
to choose a table, define a predicate with the rule-implication, and
prove something with it.  The section states the derived rules for
induction along a table constant and works one example through, at
the predecessor table, with two derivations shown step by step.  The
derivations of \S\ref{sec:acc} follow the same pattern at their
tables.

\subsection{Induction along a table constant}
\label{sec:kit}

The most common use of the rule-implication in this paper is to treat
a constant $\kc k$ of arity $2$ as a predecessor relation and to
reason by induction along it.  With
$\Wri{\kc k}(x) \equiv \forall y.\ \ri{\kc k}{x,y}{\Wri{\kc k}(y)}$
as in \S\ref{sec:gfix}, four derived rules do the work.

\begin{prop}[Derived rules for $\Wri{\kc k}$;
\isn{sgf\_ex.sgr\_acc\_ind}, \isn{sgf\_ex.sgr\_BdE0}]
\label{prop:kit}
\vp{classical; admissible rules of the host}
The following hold in the host at every table that has a constant
$\kc k$ of arity $2$; $\vdash$ is the
entailment of that host, $\Gamma$ is a well-formed context and $c$ a
well-formed motive.  In rule~1, $\Delta$ ranges over the well-formed
contexts that derive everything $\Gamma$ derives and $z$ over the
well-formed terms of \rga; in rule~2, $\Delta$ is any context; in
rules~3 and~4 the conditions on $D$ are asked in every context.
\begin{enumerate}
\item \emph{Induction along $\Wri{\kc k}$.}  To derive $c(x)$ for an
  accessible number $x$, derive $c(z)$ at an arbitrary number $z$
  from the hypothesis that $c$ holds at every $\kc k$-predecessor of
  $z$:
  \[
  \frac{\Gamma \ent \Wri{\kc k}(x) \qquad \Gamma \ent x\NN \qquad
        \Delta \ent z\NN,\ \ \Delta \ent \forall y.\ \ri{\kc k}{z,y}{c(y)}
        \ \Longrightarrow\ \Delta \ent c(z)}
       {\Gamma \ent c(x)}
  \]
\item \emph{Elimination at a predecessor.}  From
  $\Delta \ent \forall y.\ \ri{\kc k}{x,y}{c(y)}$, $\Delta \ent m\NN$
  and $\Delta \ent \ante(\kc k, x, m)$, conclude $\Delta \ent c(m)$.
\item \emph{From $\Wri{\kc k}$ to \iga's accessibility atom.}  Let $D$
  be a closed relation term of \rga that is decided at numbers, in
  the form $D(y,x) \vee \neg D(y,x)$, and such that $D(y,x)$ gives
  the antecedent $\ante(\kc k, x, y)$ at numbers $x, y$.  Then
  $\Gamma \ent \Wri{\kc k}(x)$ and $\Gamma \ent x\NN$ give
  $\Gamma \ent \Acc_D \cdot x$.
\item \emph{And back.}  Let $D$ be a closed relation term of \rga
  such that the antecedent $\ante(\kc k, x, y)$ gives $D(y,x)$ at
  numbers $x, y$.  Then $\Gamma \ent \Acc_D \cdot x$ and
  $\Gamma \ent x\NN$ give $\Gamma \ent \Wri{\kc k}(x)$, with no
  decidedness assumed.
\end{enumerate}
\end{prop}

Rule~1 is the fixed-point rule at the body of $\Wri{\kc k}$, with
its step premise stated at an arbitrary extension $\Delta$ of the
context and an arbitrary term $z$, in place of a fresh variable.
Rule~2 is how an induction hypothesis is used: a universal
elimination and rule (E).  Rule~3 is proved by rule~1 at the motive
$\Acc_D \cdot v$, with rule~2, the introduction rule of the atom and
the decidedness of $D$ in its step; rule~4 is proved by induction
along $\Acc_D$ in the host (the fixed-point rule at the body of
\iga's atom, with the motive $\Wri{\kc k}(v)$ of the extended
language), with rule (I) in its step.  \S\ref{app:kit-top} proves the
four rules and gives the two derivations of \S\ref{sec:worked} line
by line.

\subsection{A worked example: the predecessor table}
\label{sec:worked}

\paragraph{Setting up.}
Choose the table: one constant $\kc{pd}$ of arity $2$ and rank $0$,
with $\ante(\kc{pd}, x, y) = (S\,y = x)$.  The antecedent mentions no
table constant, so \cref{prop:scan} applies and $\Tpd$ is a table.
Over the numeral package, which is valued, the host at $\Tpd$
is sound and does not derive $0=1$ by \cref{thm:sound}.  Define the predicate
$\Wri{\kc{pd}}(x) \equiv \forall y.\ \ri{\kc{pd}}{x,y}{\Wri{\kc{pd}}(y)}$;
its body is in the full grammar by the added clause.  Write $W$ for
$\Wri{\kc{pd}}$ below.  A formula $W(t)$ and the formula
$\forall y.\ \ri{\kc{pd}}{t,y}{W(y)}$ convert into each other by head
reduction; a step called \emph{fold} below is \rga's conversion
rule, from the second formula to the first.

\paragraph{Derivation A: every number satisfies $W$.}
The claim is $\emptyset \hst{\Tpd} \forall x.\ W(x)$.  It is proved by
the host's number induction on $x$ at the formula $W(x)$, a formula
of the extended language.  The successor case shows rule (I) at work.
Let $\Gamma$ be a well-formed context with $\Gamma \ent a\NN$ and
$\Gamma \ent W(a)$, the induction hypothesis; the goal is
$\Gamma \ent W(S\,a)$.  Take a fresh variable $y$ and let $\Delta$ be
the context $S\,y = S\,a,\ y\NN,\ \Gamma$.
\begin{enumerate}
\item $\Gamma \ent S\,a\NN$.  \hfill (successor of a number)
\item $\Delta \ent S\,y = S\,a$.  \hfill (hypothesis; this is $\ante(\kc{pd}, S\,a, y)$)
\item $\Delta \ent a = y$.  \hfill (injectivity of successor on 2, symmetry)
\item $\Delta \ent W(a)$.  \hfill (induction hypothesis, weakened)
\item $\Delta \ent W(y)$.  \hfill (replacing equals by equals, 3 and 4)
\item $y\NN,\ \Gamma \ent \ri{\kc{pd}}{S\,a, y}{W(y)}$.
  \hfill (rule (I); slot premises 1 and $y\NN$; third premise 5)
\item $\Gamma \ent \forall y.\ \ri{\kc{pd}}{S\,a, y}{W(y)}$.
  \hfill ($\forall$-introduction at the fresh $y$)
\item $\Gamma \ent W(S\,a)$.  \hfill (fold)
\end{enumerate}
The zero case has the same shape with $\Delta$ the context
$S\,y = 0,\ y\NN,\ \Gamma$: there the hypothesis $S\,y = 0$
contradicts the derivable $\neg(S\,y = 0)$, and from the
contradiction $W(y)$ follows; rule (I), $\forall$-introduction and a
fold give $W(0)$.  Number induction then gives $x\NN \ent W(x)$, and
$\forall$-introduction gives the claim.  In step~6 rule (I)
discharges the hypothesis $S\,y = S\,a$, the antecedent.  At this
table \iga decides the antecedent, so in this step nothing is gained
over a disjunction; at the Veblen table, whose antecedent \iga does
not decide, rule (I) takes the place of the bivalence rule and rule
(E) that of the disjunctive syllogism (\S\ref{sec:veblen}).

\paragraph{Derivation B: no number is its own successor, by induction
along $W$.}
The claim is $\emptyset \hst{\Tpd} \forall x.\ \neg(x = S\,x)$.  Work
in the context $x\NN$ and take the motive $c(v) \equiv
\neg(v = S\,v)$.  By Derivation~A, $x\NN \ent W(x)$.  The fixed-point
rule~\eqref{eq:gfix} at the body of $W$, with this motive, concludes
$x\NN \ent \neg(x = S\,x)$ from this and one step premise: for a fresh number
variable $i$, with $\Delta$ the context
\[
  i\NN,\ \ \forall y.\ \ri{\kc{pd}}{i,y}{\neg(y = S\,y)},\ \ x\NN ,
\]
derive $\Delta \ent \neg(i = S\,i)$.  The second hypothesis of
$\Delta$ is the induction hypothesis: the motive holds at every
$\kc{pd}$-predecessor of $i$.\footnote{The development states that
hypothesis with the motive applied to $y$, so that the consequent of
the rule-implication is a $\beta$-redex; it is converted in
step~3(d), after rule (E).  \S\ref{app:kit-ex} shows the lines.}
\begin{enumerate}
\item $\Delta \ent i\NN$.  \hfill (hypothesis)
\item $\Delta \ent (i = S\,i) \vee \neg(i = S\,i)$.
  \hfill (an equation between numbers is decided)
\item Case $i = S\,i$.  Let $\Delta'$ be $i = S\,i,\ \Delta$.
  \begin{enumerate}
  \item $\Delta' \ent \forall y.\ \ri{\kc{pd}}{i,y}{\neg(y = S\,y)}$.
    \hfill (the induction hypothesis)
  \item $\Delta' \ent \ri{\kc{pd}}{i,i}{\neg(i = S\,i)}$.
    \hfill ($\forall$-elimination at the number $i$)
  \item $\Delta' \ent S\,i = i$.
    \hfill (the case hypothesis, symmetry; this is $\ante(\kc{pd}, i, i)$)
  \item $\Delta' \ent \neg(i = S\,i)$.  \hfill (rule (E) on (b) and (c))
  \end{enumerate}
\item Case $\neg(i = S\,i)$: the case hypothesis is the goal.
\item $\Delta \ent \neg(i = S\,i)$.  \hfill (disjunction elimination on 2, 3, 4)
\end{enumerate}
A final $\forall$-introduction gives the claim.  Step~3 is the point
of the example.  If $i$ were its own successor, then $i$ would be a
$\kc{pd}$-predecessor of itself, the antecedent $S\,i = i$ would be
true at the slots $i, i$, and rule (E) would deliver the induction
hypothesis at $i$ itself, which says that $i$ is not its own
successor.  Rule (E) asks only that the antecedent be derived in
the current context.
Steps~3(b) and~3(d) together are rule~2 of \cref{prop:kit}, applied
to 3(a), 1 and~3(c).  The
derivation of $\neg(0 = S\,0)$ in \S\ref{sec:rfix} applies
the fixed-point rule at the same body and the same motive, at the
point $0$.

\paragraph{Connecting $W$ to \iga's atom.}
Let $\mathit{pred}$ be the closed term $\lambda y\,x.\ S\,y = x$.  It
is decided at numbers, and at numbers $x, y$ the formula
$\mathit{pred}\cdot y\cdot x$ converts to the antecedent $S\,y = x$,
so rules~3 and~4 of
\cref{prop:kit} apply: in every well-formed context where $x$ is a
number, the host at $\Tpd$ derives $W(x)$ exactly when it derives
$\Acc_{\mathit{pred}}\cdot x$.  With Derivation~A the host at $\Tpd$
derives accessibility of every number along the predecessor relation,
as one sentence in \iga's own atom:
$\emptyset \hst{\Tpd} \forall x.\ \Acc_{\mathit{pred}}\cdot x$.

\paragraph{What the example shows.}
The derivations show how the rules are used, not strength: \iga
itself derives the well-foundedness sentence of the usual order of
the numbers, a fact of the \iga paper's
development~\cite{iga-paper}.\footnote{The
development of this paper does not state an \iga derivation of the accessibility
sentence along the predecessor relation itself.}  The derivations of
\S\ref{sec:four} use the pattern of rules~1 and~2 of \cref{prop:kit}, in separately
mechanized forms, at the tables of that section;
\S\ref{app:four-kits} lists the derived rules that these derivations
use.\footnote{Derivation~A uses number induction and rule (I) only.
The passage from $W$ to $\Acc_{\mathit{pred}}$ is rule~3 of
\cref{prop:kit}, whose proof applies the full fixed-point rule at the
body of $W$, a body outside the restricted grammar of
\S\ref{sec:gfix}; so \cref{thm:decided}, which is about the
restricted host, says nothing about the host's derivation of the
accessibility sentence, and the development does not show for it the
hypothesis of part~1 of \cref{thm:saturated}, that every table
constant carries its full number of arguments.}

\section{Accessibility Antecedents: Five Well-Foundedness Sentences}
\label{sec:acc}

\begin{figure}[tb]
\centering
\begin{tikzpicture}[
  sys/.style={draw, rounded corners=2pt, inner sep=3pt, font=\footnotesize, align=center},
  inc/.style={-{Stealth[length=5pt]}, semithick},
  sep/.style={-{Stealth[length=5pt]}, semithick, dashed},
  lbl/.style={font=\scriptsize, align=center, inner sep=1.5pt}]
\node[sys] (iga) at (0,0) {\iga, which is\\ the host at $\emptyset$ (\ref{thm:empty})};
\node[sys] (pd) at (-5.9,0) {host at $\Tpd$\\ with \iga's grammar};
\draw[double, semithick] (pd) -- node[lbl, above] {same judgments of the}
     node[lbl, below] {base language (\ref{thm:decided})} (iga);
\node[sys] (acc) at (-5.2,3.3) {$\Tv$: $\WF(\ltv)$\\
     $\Tbh$: $\WF(\ltbh)$\\
     $\Tu$: $\WF(\ltk k)$, each $k \ge 1$\\
     $\Tl$: $\WF(\ltw)$\\
     $\Tq$: $\WF(\ltq)$};
\node[lbl, above=1pt of acc] {\emph{accessibility antecedents}};
\draw[inc] ([xshift=-22pt]iga.north) -- node[lbl, above right, pos=0.45] {\ref{thm:empty}}
     ([yshift=4pt]acc.south east);
\draw[sep] ([xshift=-34pt]iga.north) -- node[lbl, below left, pos=0.5]
     {the sentence beside\\ each table (\ref{thm:veblen}, \ref{thm:four})}
     ([xshift=-14pt]acc.south east);
\node[sys] (tc) at (-0.2,3.3) {$\Tc$ and $\Tcq$};
\draw[inc] ([xshift=-12pt]iga.north) -- node[lbl, left, pos=0.6] {\ref{thm:empty}} ([xshift=-6pt]tc.south);
\draw[sep] ([xshift=0pt]iga.north) -- node[lbl, right, pos=0.6] {\ref{thm:cderive}} ([xshift=6pt]tc.south);
\node[sys] (t0) at (3.3,1.9) {$\Tn 0 = \Ttr$};
\node[sys] (t1) at (3.3,3.6) {$\Tn 1$};
\node[sys] (t2) at (3.3,5.3) {$\Tn 2$};
\node[lbl] (t3) at (3.3,6.5) {$\vdots$};
\node[lbl] at (5.2,6.5) {\emph{truth antecedents}};
\draw[inc] ([xshift=22pt]iga.north) -- node[lbl, above left, pos=0.5] {\ref{thm:empty}} ([xshift=-6pt]t0.south);
\draw[sep] ([xshift=34pt]iga.north) -- node[lbl, below right, pos=0.45] {$\ConIGA$ (\ref{thm:conIGA})} ([xshift=6pt]t0.south);
\draw[inc] ([xshift=-6pt]t0.north) -- node[lbl, left] {\ref{thm:family}(3)} ([xshift=-6pt]t1.south);
\draw[sep] ([xshift=6pt]t0.north) -- node[lbl, right] {$\Sn 0$} ([xshift=6pt]t1.south);
\draw[inc] ([xshift=-6pt]t1.north) -- node[lbl, left] {\ref{thm:family}(3)} ([xshift=-6pt]t2.south);
\draw[sep] ([xshift=6pt]t1.north) -- node[lbl, right] {$\Sn 1$} ([xshift=6pt]t2.south);
\draw[inc] ([xshift=-6pt]t2.north) -- ([xshift=-6pt]t3.south);
\draw[sep] ([xshift=6pt]t2.north) -- node[lbl, right] {$\Sn 2$} ([xshift=6pt]t3.south);
\node[sys] (l0) at (7.1,1.9) {$\Tlv$, bound $\Ba a$};
\node[sys] (l1) at (7.1,3.6) {$\Tlv$, bound $\Ba b$, $a < b$};
\node[sys] (l2) at (7.1,5.3) {$\Tlv$, no bound};
\draw[inc] (iga.east) -| node[lbl, below, pos=0.25] {\ref{rem:bound}} (l0.south);
\draw[inc] ([xshift=-6pt]l0.north) -- node[lbl, left] {\S\ref{sec:bounds}} ([xshift=-6pt]l1.south);
\draw[sep] ([xshift=6pt]l0.north) -- node[lbl, right] {$\Cona a$ (\ref{thm:lane})} ([xshift=6pt]l1.south);
\draw[inc] ([xshift=-6pt]l1.north) -- node[lbl, left] {\S\ref{sec:bounds}} ([xshift=-6pt]l2.south);
\draw[sep] ([xshift=6pt]l1.north) -- node[lbl, right] {$\Cona b$ (\ref{thm:lane})} ([xshift=6pt]l2.south);
\end{tikzpicture}
\caption{Which system derives which named sentence.  A node is a
system: \iga, or the host at the named table, and for the level table
$\Tlv$ also at a bound.  A solid arrow from a system $A$ to a system
$B$ says that every judgment of $A$ is a judgment of $B$.  A dashed
arrow from $A$ to $B$ carries a sentence that $B$ derives from no
hypothesis and $A$ does not; at the node on the left the sentence
stands beside its table, and at $\Tc$ and $\Tcq$ the sentences are
those of \cref{thm:cderive}.  The double line is the equality of
\cref{thm:decided}, at well-formed contexts.  Numbers refer to
theorems, and the family continues with $\Tn{n+1}$ above $\Tn n$ for
every $n$; the union of the tables $\Tn n$ (\S\ref{sec:family}) is
not drawn.  An absent arrow asserts nothing.}
\label{fig:systems}
\end{figure}
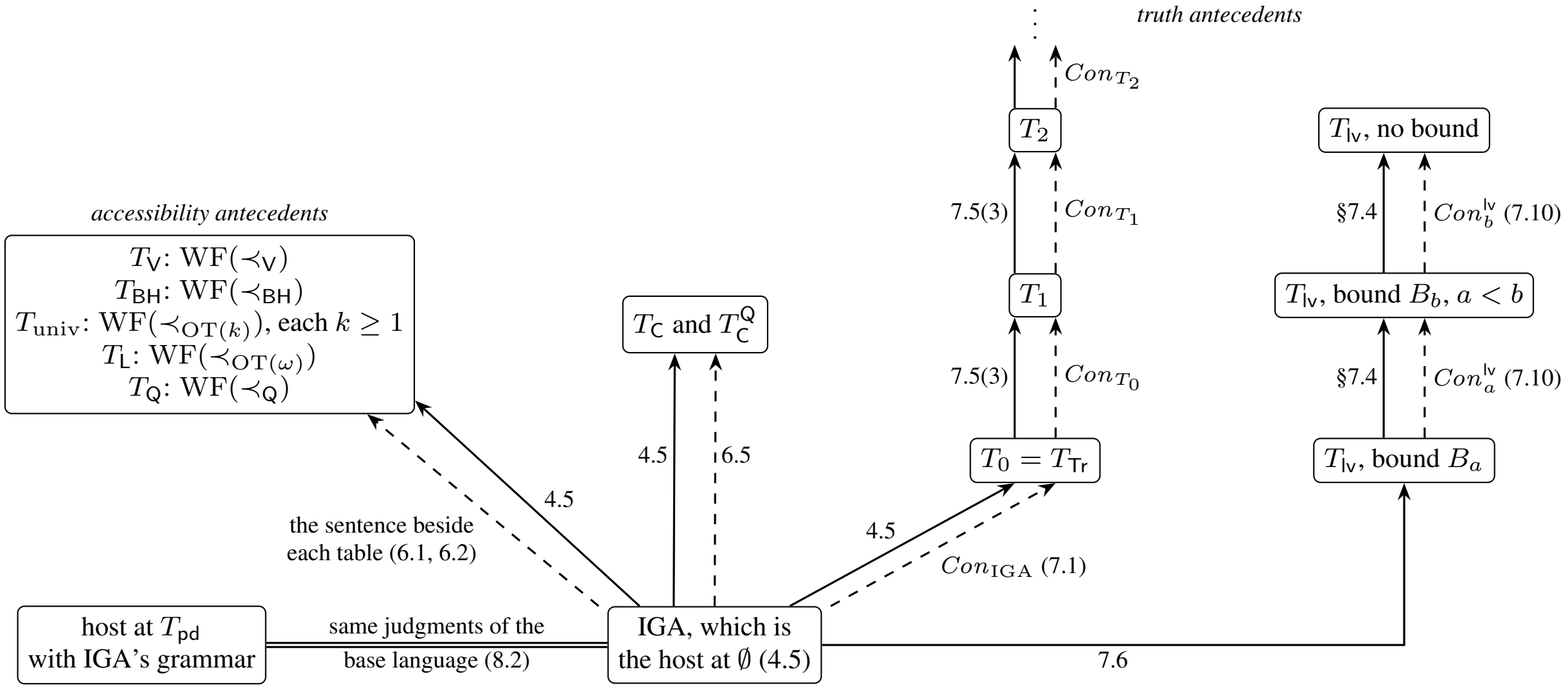

At the predecessor table the host with \iga's fixed-point grammar
derives, at well-formed contexts, exactly \iga's judgments of the
base language (\cref{thm:decided}).  This section shows five tables
at which the host derives a well-foundedness sentence that \iga does
not derive; the antecedents of these tables serve accessibility in a
notation order.  \S\ref{sec:conIGA} adds a sixth table, whose
antecedents state truth of coded sentences.  Every such result is a \emph{separation}
of the host at a table $T$ from \iga
through a sentence $\varphi$, a HOL theorem with three parts:
\begin{quote}
the host at $T$ derives $\varphi$ from no hypothesis; \iga does not
derive $\varphi$; and every judgment of \iga is a judgment of the
host at $T$.
\end{quote}
The first part is a derivation in the host at $T$.  The second part
is a classical theorem about \iga, proved in HOL from soundness theorems
for \iga with respect to models defined in HOL.  The third part is the inclusion of \cref{thm:empty}; the
theorems below state the first two parts and leave the third to that
theorem.
\Cref{fig:systems} is a map of the systems of this section and of
\S\ref{sec:truth} and \S\ref{sec:decided}, with the sentences and
inclusions that compare them.

\subsection{Well-foundedness of the Veblen order}
\label{sec:veblen}

The Veblen table $\Tv$ has one constant $\kc V$ of arity $1$ and rank
$0$ whose antecedent at the slot $d$ is \iga's accessibility atom of
the Veblen notation order at $d$:
\[
  \ante(\kc V, d) \;=\; \Acc_{\ltv}\cdot d .
\]
So $\ri{\kc V}{d}{b}$ reads ``if $d$ is accessible in the Veblen
order, then $b$''.  The antecedent mentions no table constant, so
$\Tv$ is a table for the same reason as the predecessor table.  The
difference is that \iga decides the predecessor table and does not
decide the Veblen table (\cref{cor:notdecided}).

\begin{thm}[Well-foundedness of the Veblen order;
\isn{rga.sgv\_separation}, \isn{rga.sgv\_tables\_separation}]
\label{thm:veblen}
\vp{host at $\Tv$; classical}
\begin{enumerate}
\item The host at $\Tv$ derives the well-foundedness sentence of the
  Veblen order: $\emptyset \hst{\Tv} \WF(\ltv)$.
\item \iga does not derive it: $\emptyset \nigad \WF(\ltv)$.
\end{enumerate}
With the inclusion of \cref{thm:empty} this is a separation of the
host at $\Tv$ from \iga.  By the same theorem, ``\iga'' may be read
as ``the host at the empty table'', for any arity and antecedent
functions (\isn{rga.sgv\_tables\_separation}).
\end{thm}
\isastmt{gi-not-WF-gamma0}
The literal statement of part~2 is short enough to read: $\vdash$ is
\iga's entailment, \isn{trmWF trmNatD} is $\WF$ and \isn{vOp} is
$\ltv$.  Part~2 is a theorem of the \iga paper.  That paper shows, by
a stage-indexed refinement of the omega-model, that \iga derives,
from no hypothesis, the accessibility atom at the code of a valid
Veblen notation exactly when the notation lies below
$\varphi(\omega,0)$~\cite[theorem
\isn{gi\_acc\_iff\_below\_pw}]{iga-paper}, and the notation order has
terms above that bound.  Part~1 is proved for every host
that has a constant of arity $1$ with this antecedent and
whose entailment is closed under \iga's fixed-point rule at bodies of
\iga's grammar; $\Tv$ is the smallest instance.

\pfidea
The derivation of part~1 is the derivation of $\WF(\ltv)$ in \iga
extended by the bivalence rule for $\Acc_{\ltv}$ as a primitive
rule~\cite[theorem \isn{giv\_WF\_gamma0\_price}]{iga-paper}, with a
rule-implication in the place of the rule's disjunction: the one use
of the rule becomes an introduction, and the uses of the disjunction
become eliminations.  The mechanization proves that derivation
once, for every calculus with \iga's fixed-point rule that is closed
under the bivalence rule
(\isn{gcalc\_gfix.g\_WF\_gamma0\_of\_accbiv}); \iga's own entailment
is not closed under the rule (\isn{gi.gi\_not\_AccBiv}).  In outline
that derivation runs as follows.  A term of the Veblen notation is $0$, a sum, or a principal
term $\varphi(c,d)$, where $\varphi$ is the two-argument Veblen
function; the reader needs only that terms are built in these three
ways.  The main induction shows every code accessible; the case
that carries the weight is the principal one,
and it rests on a lemma about the motive
\[
  \mathrm{RC}(c,d) \;\equiv\; \text{``every valid principal code with
  fields $c$ and $d$ is accessible''},
\]
where a principal code with fields $c$ and $d$ is a code of
$\varphi(c,d)$.
The lemma says that for an accessible $c$ the function
$\varphi(c,\cdot)$ carries accessible arguments to accessible values,
and it is proved by fixed-point induction along the order at $c$.
The motive of that induction says ``for every accessible $e$,
$\mathrm{RC}(c,e)$'', a conditional whose hypothesis is an
accessibility atom.  In that derivation the motive is written
\[
  \forall e.\ \neg\Acc_{\ltv}(e) \,\vee\, \mathrm{RC}(c,e),
\]
and, at a fresh number $e$, that derivation obtains the disjunction
from the hypothetical derivation of $\mathrm{RC}(c,e)$ under
$\Acc_{\ltv}(e)$ by the bivalence rule.  That is the single place where that derivation uses the bivalence rule.

In the host the motive is written with the table constant instead:
\[
  \forall e.\ \ri{\kc V}{e}{\mathrm{RC}(c,e)} .
\]
Rule (I) establishes it at a fresh number $e$ from the same
hypothetical derivation: the slot $e$ is a number, and the antecedent
of $\kc V$ at $e$ is the hypothesis $\Acc_{\ltv}(e)$.  Where that derivation later uses the motive at an accessible $e'$ by
disjunctive syllogism, the host uses rule (E).  The remaining steps are those of that derivation.  The general principal step and the derived rules it uses (induction
along an accessibility atom, the introduction of a universal and of
accessibility, the case split on the shape of a code) are re-proved
in the host, because they are used in contexts that contain
rule-implications; the facts about codes that the development proves
for every calculus with \iga's fixed-point rule are used at the
host's entailment restricted to conclusions of \rga's language, which
is such a calculus (\cref{lem:veb-iface}).  \S\ref{app:veb} gives the
derivation lemma by lemma, with the step that uses rules (I) and (E)
as numbered lines (\cref{lem:veb-rcs}), and lists the facts imported
for part~2.

\medskip
Two observations about this proof are taken up later.
First, the fixed-point rule is applied to \iga's own accessibility
body, at a \emph{motive} that contains a rule-implication; no body
contains one, so the same derivation goes through in the host
restricted to \iga's grammar (\cref{cor:notdecided}).  Second, the
derivation is a transcription: a rule that \iga lacks is replaced by a
rule-implication whose antecedent is the atom the rule would decide.
\vp{classical} Beyond this one sentence, every judgment of \iga extended by the
bivalence rule for $\Acc_{\ltv}$ is a judgment of the host at $\Tv$;
\cref{thm:eqgiv} states the exact relation for the host restricted to
\iga's grammar.

\subsection{Four further notation orders}
\label{sec:four}

The pattern of \S\ref{sec:veblen} repeats at four further notation
orders.

\begin{thm}[Four further well-foundedness sentences;
\isn{rga.sgs\_separation\_omega}, \isn{rga.sgs\_separation\_q}]
\label{thm:four}
\vp{hosts at the named tables; classical}
Each of the following hosts derives the named sentence from no
hypothesis, and \iga does not derive that sentence.
\begin{enumerate}
\item The host at $\Tbh$ derives $\WF(\ltbh)$.
\item For every $k \ge 1$, the host at the universal table $\Tu$
  derives $\WF(\ltk k)$.
\item The host at $\Tl$ derives $\WF(\ltw)$.
\item The host at $\Tq$ derives accessibility of every number in the
  own-terms order, $\forall x.\,\Acc_{\ltq}(x)$, and the
  well-foundedness sentence $\WF(\ltq)$; \iga derives neither.
\end{enumerate}
With the inclusion of \cref{thm:empty}, each item is a separation of
the named host from \iga.
\end{thm}

In part~2, ``for every $k \ge 1$'' is quantification in HOL: the
theorem gives one derivation for each $k$, all at the one table
$\Tu$, and the paper derives no sentence of the host at $\Tu$ that
quantifies over $k$.

The orders $\ltbh$ and $\ltk 1$ are two comparison terms for the
countable part of Buchholz's notation at level $1$, over two codings
of its terms (\lab{classical} by the bridge theorem of
\S\ref{app:cmp-bridge}; the derivations below do not use it).  The
host at $\Tbh$ derives the sentence of part~2 at
$k = 1$ as well, and with it a sentence of first-order arithmetic.

\begin{prop}[The level-$1$ sentences at $\Tbh$;
\isn{rga.sgb\_T\_WF\_ot1}, \isn{rga.sgb\_T\_B87\_lit1}]
\label{prop:bh1}
\vp{derived, in the host at $\Tbh$}
The host at $\Tbh$ derives, from no hypothesis,
\begin{enumerate}
\item the well-foundedness sentence $\WF(\ltk 1)$, and
\item the termination sentence of level~$1$,
  $\mathit{Ter}_1 \equiv \forall n.\,\exists j.\ F_1 \cdot n \cdot j = 0$
  (\S\ref{sec:cmp-term}).
\end{enumerate}
Both are the sentences that the host at $\Tu$ derives at $k = 1$
(\cref{thm:four}, part~2, and \S\ref{sec:cmp-term}): the same closed
terms of \rga, not sentences equivalent to them.
\end{prop}
\isastmt{sgb-T-WF-ot1}
\isastmt{sgb-T-B87-lit1}

\pfidea
Part~1 of \cref{thm:four} gives $\WF(\ltbh)$.  Let $c$ be the closed
term of \rga that computes the canonical form of a code.  \rga
derives, for numbers $y$ and $x$, that $y \ltk 1 x$ implies
$c(y) \ltbh c(x)$ (\isn{rga.sgbb\_transport}): the comparison, the
test for countable terms and the validity test of the coding of
$\ltk 1$ imply, at codes whose labels are at most $1$, the
corresponding tests of the coding of $\ltbh$ at the canonical forms,
by inductions on codes with decided motives.  Well-foundedness passes from an order to
a decided order that a closed total term maps into it, in every
calculus with \iga's fixed-point rule: induction along $\ltbh$ at
the motive ``every $u$ with $c(u) = z$ is accessible in $\ltk 1$''
(\isn{gcalc\_gfix.sgbb\_g\_WF\_img}).  This step uses no
rule-implication.  Part~2 follows from part~1 by the rule that gives
$\mathit{Ter}_k$ from $\WF(\ltk k)$ at every table
(\isn{sgf\_host.sgc\_B87\_lit\_T}).  \S\ref{app:four-bh1} gives the
proof.

\medskip
The proposition holds at every table with the two constants of
$\Tbh$ (\isn{sgb\_ex.sgbb\_WF\_ot1}, \isn{sgb\_ex.sgb\_B87\_lit1}).
It compares the tables $\Tbh$ and $\Tu$ in nothing but this: the
same two sentences, $\WF(\ltk 1)$ and $\mathit{Ter}_1$, are derived
at both.  By \cref{thm:four},
part~2, \iga does not derive $\WF(\ltk 1)$; the paper states no
theorem that \iga does not derive $\mathit{Ter}_1$.

\Cref{tab:four} lists the tables, and a paragraph each says what is
new in the table; the paper does not print the derivations.  For
$\ltbh$ and $\ltk k$ they follow the \iga paper's derivations of the
same sentences from bivalence rules~\cite{iga-paper}, with
rule-implications in place of those rules.  For $\ltw$ the \iga paper
has no derivation from rules to follow: it obtains the sentence from
an adopted claim, a sentence added as an axiom.  The order $\ltq$
does not occur there.  These two derivations rest on the level slot.
The derivations for $\ltbh$, $\ltk k$ and $\ltw$ use the added
grammar clause of \S\ref{sec:gfix} (Appendix~\ref{app:mech} says how
this is checked); the derivation for $\ltq$ uses it through derived
rules for constants with a level slot.

\begin{table}[H]
\centering
\footnotesize
\setlength{\tabcolsep}{4pt}
\begin{tabular}{@{}p{0.135\linewidth}>{\raggedright\arraybackslash}p{0.17\linewidth}>{\raggedright\arraybackslash}p{0.32\linewidth}>{\raggedright\arraybackslash}p{0.09\linewidth}>{\raggedright\arraybackslash}p{0.08\linewidth}p{0.065\linewidth}@{}}
\toprule
Sentence & In words & Table, and what is new in it & Derived by & Not derived by & Theorem\\
\midrule
$\WF(\ltbh)$
  & Buchholz's notation, countable part at level $1$, is
    well-founded
  & $\Tbh$, both constants of rank $0$: $\kc A$ of arity $1$ with
    antecedent $\Acc_{\ltbh}(d)$; $\kc R$ of arity $2$ whose
    antecedent is the comparison $R_1(j,x)$ of a restricted order.
    New: accessibility in rule-implication form.  This host also
    derives $\WF(\ltk 1)$ and the termination sentence
    $\mathit{Ter}_1$ (\cref{prop:bh1})
  & host at $\Tbh$ & \iga & \ref{thm:four}(1)\\
$\WF(\ltk k)$,\newline each $k \ge 1$
  & the same at level $k$
  & $\Tu$, the universal table, which has constants $\kc R_i$ of
    arity $2$ and $\kc M_i$ of arity $1$ for $i < k$.  New: one pair
    of constants per level of the notation, each mentioning those of
    lower rank
  & host at $\Tu$ & \iga & \ref{thm:four}(2)\\
$\WF(\ltw)$
  & the same at all finite levels
  & $\Tl$: $\kc K$ of arity $3$ and rank $0$, three further constants
    of rank $1$.  New: the antecedent of $\kc K$ mentions $\kc K$
    under a guard literal
  & host at $\Tl$ & \iga & \ref{thm:four}(3)\\
$\WF(\ltq)$
  & a notation indexed by its own countable terms is well-founded
  & $\Tq$: the constants of $\Tl$ over a package whose comparison
    term is $\ltq$.  New: the antecedent of $\kc K$ begins with
    $\Acc_{\ltq}(u)$, the accessibility conjunct
  & host at $\Tq$ & \iga & \ref{thm:four}(4)\\
\bottomrule
\end{tabular}
\caption{The four further well-foundedness sentences of
\cref{thm:four}.}
\label{tab:four}
\end{table}

\paragraph{$\ltbh$: accessibility in rule-implication form.}
The \iga paper derives $\WF(\ltbh)$ from one bivalence rule, by way
of a second, restricted order $R_1$ and its accessible part.  The
table $\Tbh$ has a constant $\kc A$ that plays the part of $\kc V$
above, and a constant $\kc R$ of arity $2$ whose antecedent at the
slots $x, j$ is the comparison $R_1(j,x)$.  The accessible part of
$R_1$ is then written in rule-implication form,
$\Wri{\kc R}(x) \equiv \forall j.\ \ri{\kc R}{x,j}{\Wri{\kc R}(j)}$,
exactly as $\Wri{\kc{pd}}$ at the predecessor table, and the
fixed-point rule is applied at this body.

\paragraph{$\ltk k$: one pair of constants per level.}
For a fixed $k \ge 1$ the pattern is iterated $k$ times: for each
$i < k$ a constant $\kc R_i$ gives the $i$-th restricted order in
rule-implication form, and a constant $\kc M_i$ has as its antecedent
the side condition that restricts that order, a conjunction of
accessibility statements for the orders before it; the antecedent of
$\kc R_i$ mentions $\kc R_0, \ldots, \kc R_{i-1}$.  The derivation is
stated for every table with such constants.  To state the separation
for every $k$ at one fixed system, the paper uses a single table that
already contains every constant one could want, the \emph{universal
table} $\Tu$, which \S\ref{sec:table} describes.

\paragraph{$\ltw$: a level slot and guarded self-mention.}
The order $\ltw$ has all finite levels of Buchholz's system at once,
and one sentence speaks of all of them.  The tables of $\ltk k$ are
stratified by rank alone and spend a pair of constants on each level
of the notation.  The table $\Tl$ uses the level slot instead.  Its constant
$\kc K$ is the one displayed in~\eqref{eq:anteK}: its first slot
holds a level of the notation, and its antecedent at level $u$
mentions $\kc K$ itself at levels $v$ under a guard literal that puts
$v$ below $u$ in the order of the numbers.  One constant thus defines
a family of predicates indexed by a number that the host can quantify
over.  $\Tl$ is a table over the numeral package, and no assignment
of ranks makes it a table without self-mention.

\paragraph{$\ltq$: a table that qualifies through the accessibility
conjunct.}
The own-terms order belongs to a notation system whose levels are
indexed not by numbers but by the system's own countable terms.  The
table $\Tq$ has the constants of $\Tl$ over an order package whose
comparison term is the comparison $\ltq$ of those terms themselves.
Its table condition holds by the second alternative of the
accessibility condition: the antecedent of $\kc K$ at the level
$u$ is literally $\Acc_{\ltq}(u) \wedge \ldots$, so the table
qualifies with no fact about well-foundedness of $\ltq$.  In HOL the
reading of the order on the numbers is well-founded, by the host's
soundness; and the order on the valid countable terms, which that
reading codes, is well-founded by a direct proof that uses no host.  \vp{classical} The weight of the proof by soundness is in the level
evaluation of \S\ref{sec:sound}: it is defined by a recursion that,
within a rank, descends only from levels in the accessible part of
the order, and so it is a definition whatever the order is.
Soundness, applied to the host's derivation that every number is
accessible, then shows that every number is in that accessible part
(\isn{rga.sgq\_wf}).

\pfidea[ for the parts about \iga]
That \iga does not derive the four sentences is proved by one
method.  For each order there is a strictly monotone map, defined in
HOL, from the valid Veblen notations below $\varphi(\omega,0)$ into
the not-refuted relation of the order's comparison term (the pairs
of numbers at which the term is not false in the omega-model).
A derivation of $\WF$ of the order in \iga would then contradict the
\iga paper's stage-indexed soundness theorem, the theorem behind the
characterization quoted after \cref{thm:veblen}, as in part~2 of that
theorem.  For
the own-terms order the map is a composed embedding, and the
accessibility form of the non-derivability goes through the
well-foundedness form.  The embeddings are pure HOL; the argument is classical and uses no property of the hosts.  Appendix~\ref{app:four-top} sketches the proof of \cref{thm:four}: the method for the parts about \iga, and the route of each derivation.

\subsection{One table for all}
\label{sec:table}

Apart from $\Tu$, the tables of \S\ref{sec:veblen} and
\S\ref{sec:four} are small and separate, one per sentence.  A reader may fairly ask for one system.
Two tables answer, each a single fixed table in which a constant's
code carries its own definition.

\paragraph{The universal table.}
In the universal table $\Tu$ every number from $1000$ on is a
constant: the code of a constant determines
a formula with free slot variables, the \emph{template}, together
with an arity and a rank.  The code is \emph{good} when the template
is well-formed, has its free variables among the slots and mentions
only constants of strictly lower rank.  The antecedent of a good code
is the template with the slots substituted; every other code has as
its antecedent the false equation $0 = 1$, so that the constant is
harmless.  $\Tu$ is a table over every order
package and has no self-mention.  Choosing a table then amounts to
writing down templates.  $\Tu$ is the table of part~2 of
\cref{thm:four}.

\paragraph{The consolidated table.}
The \emph{consolidated table} extends $\Tu$ by the level slot and
delivers three things: one fixed, infinite,
primitive recursive table; the sentences of \S\ref{sec:veblen},
\S\ref{sec:four} and \S\ref{sec:conIGA}
derived again at that one table (\cref{thm:cderive}); and a guarantee
that admitting further orders later never invalidates an earlier
derivation (\cref{thm:ctable}, part~3).  The table comes in two
versions: the four well-foundedness sentences and $\ConIGA$ are
derived in the version $\Tc$, and accessibility of every point along
$\ltq$ and $\WF(\ltq)$ in the version $\Tcq$.  The version $\Tc$ is also the table at
which \cref{thm:pg} states proof-groundedness.
Appendix~\ref{app:ctable} gives the details.

The constants of the consolidated table are again all
numbers from $1000$ on, and a constant's code carries its own
definition: a kind, a formula template, an arity and a rank.  For
instance, a code of the \emph{plain} kind with the template
$S\,y = x$ in the slot variables $x, y$ and arity $2$ would be a
constant with the antecedent of $\kc{pd}$.  A constant of the plain
kind is as in $\Tu$: its antecedent is its template at
the slots, and the template mentions only constants of lower rank.
A constant of the \emph{leveled} kind has positive arity and reads
its first slot as a level; its template may mention constants of its
own rank, itself included, under the guard discipline of
Definition~\ref{def:table}, and its antecedent is generated as
$\Acc_{R}(t_1) \wedge \text{template}$, with $R$ the comparison term
that the order package gives at the constant's rank.  A leveled
constant therefore qualifies through the accessibility conjunct.
In the consolidated table a code is \emph{good} when it is well-formed for its kind
and every constant its template mentions is good or \emph{void};
the void constants are those of one further kind, void in every
version, which serves as the target of the renaming in
\cref{thm:ctable} below.  Whether a code is good depends
only on the code and the set of assigned identifiers introduced
next, and is primitive recursive when that set is.  A code that is
not good gets the antecedent $0=1$.

The table has two parameters: an order package, whose comparison
terms enter the antecedents of the leveled constants (the templates,
their decoding and goodness do not depend on it), and a set of
\emph{assigned} order identifiers that says at which ranks leveled
constants are admitted.  The default version $\Tc$ assigns three
orders: the order of the numbers, the order of Cantor normal form
codes, and a projected notation order used for $\ltw$.  A second
version $\Tcq$ assigns, in addition to these three orders, the
own-terms order $\ltq$.

\begin{thm}[The consolidated table; \isn{rga.sc\_tab},
\isn{rga.sc\_sound}]
\label{thm:ctable}
\vp{classical}
For every set of assigned identifiers:
\begin{enumerate}
\item the consolidated table is a table over every order package;
\item over every valued order package its host is sound for the
  certificate evaluation and does not
  derive $0=1$;
\item \emph{Extension.}  Let a second table over some order package
  have the same constants and agree with the consolidated table, in
  arity and antecedent, at the good and void constants of the
  consolidated table.  Then every judgment that the host at the
  consolidated table derives and whose
  formulas mention only those constants is a judgment of the host at
  the second table; a judgment that mentions other constants is one
  after those are renamed to void constants.
\end{enumerate}
\end{thm}

Part~1 has no hypothesis on the order: the conditions of
Definition~\ref{def:table} hold for syntactic reasons, through the
accessibility conjunct.  Part~3 is what lets the table grow by
assigning orders to identifiers that were reserved: what a version
derives about its good and void constants,
every table that agrees with the version at those constants derives.
\S\ref{app:ct-tab} sketches the proof of the theorem.

\begin{thm}[Sentences derived at the consolidated table;
\isn{rga.scc\_ConIGA}, \isn{rga.scq\_acc\_all}]
\label{thm:cderive}
\vp{hosts at $\Tc$ and $\Tcq$}
The host at $\Tc$ derives, each from no hypothesis, $\WF(\ltv)$,
$\WF(\ltbh)$, $\WF(\ltk k)$ for every $k \ge 1$, $\WF(\ltw)$ and
$\ConIGA$.  The host at $\Tcq$ derives $\forall x.\,\Acc_{\ltq}(x)$
and $\WF(\ltq)$ (\isn{rga.sgsc\_WF}).
\end{thm}

\S\ref{app:ct-der} sketches the proof and names the route of each
sentence.

For the own-terms order the consolidated table thus gives both
sentences of part~4 of \cref{thm:four}, and the host at $\Tcq$ also
derives the termination sentence $\mathit{Ter}_\omega$ of
\S\ref{sec:cmp-term} (\isn{rga.sgcw\_B87W\_sc}).  \vp{classical} The
separation of that part holds at $\Tcq$ as well: \iga does not derive
$\WF(\ltq)$, and every judgment of \iga is a judgment of the host at
$\Tcq$ (\isn{rga.sgsc\_separation}).  With
the inclusion of \iga and second incompleteness for \iga, the
separation of \cref{thm:conIGA} holds at $\Tc$ as well.  The family
of \S\ref{sec:family} and the level table of \S\ref{sec:level} are
tables of their own and are not obtained inside the consolidated
table.

The universal table and the consolidated table have infinitely many
constants.  \vp{classical} Second incompleteness holds at $\Tu$,
$\Tc$ and $\Tcq$ in the form that \S\ref{sec:goedel} gives for such
tables: at every choice of indices that satisfies the interface of
indices for the checker, the host does not derive, from no
hypothesis, the consistency sentence of the checker at those indices,
and that checker is faithful to the host for closed proofs from no
hypothesis (\isn{sri\_tab\_rev.hgt\_goedel2\_ix}, of which the three
tables are instances).  Such indices exist, and three facts state the
result at one such choice each, given by an existential
(\isn{rga.hgt\_rku\_goedel2}, \isn{rga.hgt\_P0\_goedel2},
\isn{rga.hgt\_Q\_goedel2}).
At a table whose constants form a finite list the indices of
\cref{thm:g2} are written out; at these three tables the paper prints
no index terms.

A user who prefers not to set up a
table at all can work in the universal table or the consolidated
table: there, choosing a
constant is writing down a template with free slot variables, an
arity and a rank above the ranks of the constants it mentions.  The
code built from these, of the plain kind in the consolidated table,
is already a constant of the system with that template as its
antecedent, provided the code is good.  A leveled constant is chosen
in the same way, with a template that may mention constants of its
own rank under the guard discipline; its antecedent is the generated
accessibility conjunct followed by the template.  No rule or table
entry is ever added.

\section{Truth Antecedents: Consistency Sentences, Step by Step}
\label{sec:truth}

The tables of \S\ref{sec:acc} have antecedents for accessibility.
This section turns to the second kind of antecedent, truth of a coded
sentence, and to the sentences that such antecedents yield:
consistency sentences.  A table with a truth constant gives \iga's
consistency sentence (\S\ref{sec:conIGA}).  A host at a finite table
over a valued order package does not derive the consistency sentence
of its own checker (\S\ref{sec:goedel}).  The step from \iga to the truth-constant table
repeats along a family of growing tables (\S\ref{sec:family}).  One
table whose truth constant carries a level slot shows the same
pattern along a bound on rule (I) (\S\ref{sec:level}).  At that
table one statement about truth quantifies over the level inside the
host (\S\ref{sec:open}); the bounds may be taken along a notation
order (\S\ref{sec:lanecnf}); and the leveled truth constant names
classes, with membership read as truth at a level
(\S\ref{sec:classes}).  \S\ref{sec:userterms} says what these
devices offer a user.

\subsection{\iga's consistency sentence}
\label{sec:conIGA}

The \emph{truth-constant table} $\Ttr$ has two
constants of rank $0$.  The constant $\kc U$ has arity $1$ and
antecedent $\ante(\kc U, c) = \Tr\cdot c$, where $\Tr$ is \iga's
truth term: so $\ri{\kc U}{c}{b}$ reads ``if the sentence coded by
$c$ is true, then $b$''.  A constant whose antecedent is truth of a
coded sentence is called a \emph{truth constant}.  The constant $\kc H$ has arity $2$ and is
the companion of $\kc U$ for hypothesis lists: the antecedent of $\kc H$ at $z, h$ says
that every entry of the coded hypothesis list $h$ is true under the
coded environment $z$.  Both antecedents are terms of \iga and
mention no table constant.  The truth term is a fixed point of \iga
(\S\ref{sec:bg}), not a predicate with axioms.  In the host one has
of it the clause-wise laws as derivable rules in both directions,
determinacy of its values, and induction on truth by the fixed-point
rule (\S\ref{app:tr-conIGA}); the paper derives no single
biconditional sentence ``$c$ is true if and only if \ldots''.

\begin{thm}[\iga's consistency sentence; \isn{rga.c3\_T\_ConIGA},
\isn{rga.c3\_separation}]
\label{thm:conIGA}
\vp{host at $\Ttr$; classical}
\begin{enumerate}
\item The host at $\Ttr$ derives \iga's consistency sentence:
  $\emptyset \hst{\Ttr} \ConIGA$.
\item \iga does not: $\emptyset \nigad \ConIGA$.
\end{enumerate}
With the inclusion of \cref{thm:empty} this is a separation of the
host at $\Ttr$ from \iga.
\end{thm}
\isastmt{gi-goedel2-ConIGA}

\pfidea
Part~2, whose literal statement is the line above, is second
incompleteness for \iga (\S\ref{sec:bg}).  Part~1
re-runs, in the host, the derivation by which \iga extended with
bivalence of its truth term derives $\ConIGA$~\cite{iga-paper}.  That
derivation folds over a coded proof and shows, node by node, that an
accepted judgment is true under its hypotheses: ``if the hypotheses
are true then the conclusion is true'', a conditional with truth
atoms as hypotheses.  With bivalence of truth the conditional is a
disjunction; in the host the conditional of a node is a rule-implication at $\kc H$, and two auxiliary conditionals are rule-implications at $\kc U$.  The fold has one case for each detector of \iga's checker,
forty-two in all.  As in \S\ref{sec:veblen}, the fixed-point rule is
applied only at bodies of \iga's grammar.  The derivation is given
in \S\ref{app:tr-conIGA}.

\medskip
The fold follows a pattern that is known from axiomatic theories of
truth.  A compositional truth theory proves the reflection principle
of its base theory, hence the consistency of the base theory, by an
induction along a coded proof which shows that every step preserves
truth~\cite[Theorem~2.5.3 and Corollary~2.5.4]{feferman91reflecting}.
As there, the induction is at a motive that contains the truth
notion; without induction for such formulas, compositional truth is
conservative over its base
theory~\cite{kotlarski81construction,leigh15conservativity}.  The
difference is in what carries the truth notion: here truth is a
hypothesis of a conditional over a certificate semantics, and there a
truth predicate with axioms over a classical base theory.  Of the
pattern, the development states the fold as a derived rule and the
consistency sentence.  In the rule the proof code is a term $x$ that
the host derives to be a number: the host derives that if \iga's
checker accepts $x$, then at every node of $x$ and for every coded
environment there is the rule-implication at $\kc H$ from the truth
of the node's hypotheses to the truth of its conclusion
(\isn{c3\_exG.c3\_fold}).  The development also states a closed
reflection sentence, quantified over the codes of proofs and of
conclusions, in the form that this pattern suggests: what \iga's
checker accepts is true, with \iga's truth term for ``true''.

\begin{prop}[A reflection sentence for \iga; \isn{rga.c3\_T\_Rfn},
\isn{rga.c3\_Rfn\_sep}]
\label{prop:rfn}
Let
\[
  \mathit{Rfn}_{\mathrm{IGA}} \;\equiv\; \forall p.\,\forall c.\
    \mathrm{Chk}_{\mathrm{IGA}}(p, c) \;\to\;
    \bigl(\mathrm{cl}(c) \;\to\; \mathsf{V}(c, 1)\bigr),
\]
where $\mathrm{Chk}_{\mathrm{IGA}}(p, c)$ says that \iga's checker
accepts $p$ as a proof, from no hypothesis, of the conclusion with
the code $c$; $\mathrm{cl}(c)$ is a primitive recursive test that the
term coded by $c$ is closed; and $\mathsf{V}(c, 1)$ is \iga's truth
term at the code $c$ and the value $1$: ``the term coded by $c$ has
the value true''.  Both arrows are \rga's implication, the
disjunction of the negated antecedent with the consequent, and both
antecedents are decided at numbers.  $\mathit{Rfn}_{\mathrm{IGA}}$ is a sentence
of the base language (\isn{rga.c3Rfn\_def}).
\begin{enumerate}
\item \vp{derived, in the host at $\Ttr$} The host at $\Ttr$ derives
  it: $\emptyset \hst{\Ttr} \mathit{Rfn}_{\mathrm{IGA}}$.
\item \vp{derived, in \rga} From it as a hypothesis, \rga derives
  \iga's consistency sentence:
  $\mathit{Rfn}_{\mathrm{IGA}} \rgad \ConIGA$.
\item \vp{classical} \iga does not derive it:
  $\emptyset \nigad \mathit{Rfn}_{\mathrm{IGA}}$.
\end{enumerate}
With the inclusion of \cref{thm:empty}, parts~1 and~3 are a
separation of the host at $\Ttr$ from \iga through a second sentence.
\end{prop}
\isastmt{c3-Rfn-not-iga}

\pfidea
Part~1 is the derivation of \cref{thm:conIGA}, part~1, with the
conclusion left open.  Let $p$ and $c$ be numbers, and assume that
the checker accepts $p$ for $c$ and that $c$ passes the closedness
test; both formulas are decided, so the two implications may be
introduced from these assumptions.  The fold gives the rule-implication
at $\kc H$ for every node of $p$, and at the root, a node with no
hypotheses and a closed conclusion, rule (E) gives the truth of the
root's conclusion under the empty substitution.  The checker's
acceptance says that this conclusion is $c$; that an accepted
conclusion is well-formed and the code of a term follows from the
acceptance, by an invariant of \iga's detector table, and for such a
code the empty substitution changes nothing.  Hence
$\mathsf{V}(c, 1)$.  For part~2, instantiate the hypothesis at $p$
and at the code of $0 = 1$, which is closed: if the checker accepts
$p$ for that code, the truth term gives the code of $0 = 1$ the value
true, and \rga refutes that; since the checker's formula is decided,
its negation follows.  Part~3: \iga contains \rga and is closed under
cut, so by part~2 a derivation of $\mathit{Rfn}_{\mathrm{IGA}}$ in
\iga would give one of $\ConIGA$, against part~2 of
\cref{thm:conIGA}; the line above is its literal statement.
\S\ref{app:tr-rfn} gives the proof.

\medskip
The sentence is about \iga's truth term and not about derivability:
its consequent is the truth atom at the code $c$, not the sentence
that $c$ codes.  It speaks
of proofs from no hypothesis and of closed conclusions only; the
fold, as a derived rule, is the statement about open conclusions
under hypotheses.  And like \cref{thm:conIGA}, part~3 concerns
derivability in \iga from no hypothesis and rests on second
incompleteness for \iga.

\medskip
The host at $\Ttr$ is sound for its certificate evaluation and does
not derive $0=1$, both as instances of \cref{thm:sound}.  With the
faithfulness of \iga's checker these give a proof in HOL that \iga
does not derive $0=1$ which passes through the host's derivation of
$\ConIGA$ and uses no soundness fact of \iga.  The table $\Ttr$ is
finite, and the numeral package is valued, so by \cref{thm:pg} the
host at $\Ttr$ is proof-grounded.

\Cref{thm:conIGA} does not show that the rule-implication is what the
sentence turns on: other systems derive $\ConIGA$ as well.  \iga with
bivalence of the truth term does, a system that the \iga paper shows
sound for a closed-off model and not sound for the
omega-model~\cite{iga-paper}, and so do the systems of the companion
papers that adopt consistency claims~\cite{goedel-paper,iga-paper}.
And $\Tr$ is not a derivability predicate: it is a truth term for
\iga's language, whose laws the host derives clause by clause.

\subsection{Second incompleteness at a host}
\label{sec:goedel}

The host at the truth-constant table derives the consistency sentence
of \iga, the host at the empty table.  Does a host derive the
consistency sentence of its own checker?  At finite
tables over a valued order package the host does not derive that
sentence (\cref{thm:g2}).

Let $T$ be a table whose constants are listed by a finite list, with
primitive recursive coders (\S\ref{sec:pg}; every finite table
qualifies).  The host at $T$ has a proof checker of the kind recalled
in \S\ref{sec:bg}: \rga's detector list, extended by detectors for
the host's additional rules, which are rules (I) and (E) at the
constants of the list, the rules read over the extended language, and
the fixed-point rule with its grammar.  Write
$\mathrm{Chk}_T$ for the compiled checker and
\[
  \mathit{Con}_T \;\equiv\; \forall p.\ \neg\,\mathrm{Chk}_T(p, \lceil 0 = 1\rceil)
\]
for its consistency sentence, a sentence of \rga's language.

\begin{lem}[The checker is faithful;
\isn{sri\_tab\_re.c3x\_hostLg\_faithful\_fin}]
\label{lem:faithful}
\vp{classical; derivations in RGA}
For such a table $T$, every proof list $P$ and every term $c$, \rga
derives that the checker accepts the codes of $P$ and $c$ exactly
when $P$ is a proof of $c$ from no hypothesis in the host at $T$.
\end{lem}

Through \cref{lem:faithful}, $\mathit{Con}_T$ may be read,
classically, as ``the host at $T$ does not derive $0=1$''.  The
proof of \cref{lem:faithful} is outlined in \S\ref{app:tr-faithful}.

\begin{thm}[Second incompleteness at finite tables;
\isn{sri\_tab\_re.hg2\_goedel2\_fin}]
\label{thm:g2}
\vp{classical}
Let $T$ be a table with primitive recursive coders whose set of
constants is the set of a finite list, over a valued order package.
Then the host at $T$ does not derive its checker's consistency
sentence from no hypothesis: $\emptyset \nhst{T} \mathit{Con}_T$.
\end{thm}

\pfidea
The proof is the textbook argument, run once for an arbitrary
detector list: given a checker that fires
exactly at the steps of a system, contains \rga's detectors and
satisfies the shift law of the detector tables, if the system, read
at contexts and conclusions of \rga's language, does not derive $0=1$
then it does not derive the
checker's consistency sentence.  The hypothesis is discharged by
\cref{thm:sound}, which is where the valued-package hypothesis is
used.  \S\ref{app:tr-g2} states the general theorem with its
assumptions and gives the argument.

\medskip
The theorem speaks of derivability from no hypothesis and of one
sentence, the consistency sentence of this checker; it is not a
statement about every sentence that expresses the consistency of the
host.  The checker reads the table through three primitive recursive
indices, for membership among the constants, for the arities and for
the codes of the antecedents at variable slots, and the \emph{index
interface} asks that the indices compute these
(Definition~\ref{def:tr-ix}).  At a
finite list of constants the indices are written out, and
$\mathit{Con}_T$ above is the sentence of the checker at them.

The restriction to finite lists of constants is not a restriction of
the argument.  The development states the theorem at every table with
primitive recursive coders and all indices that satisfy the
interface, with the consistency of the host as a hypothesis
(\isn{sri\_tab\_re.hg2\_goedel2\_host}).
\vp{classical} At every table with primitive recursive coders over a
valued order package, the conclusion of \cref{thm:g2} and the
faithfulness of \cref{lem:faithful} hold for the checker at every
choice of indices that satisfies the interface
(\isn{sri\_tab\_rev.hgt\_goedel2\_ix}), and indices that satisfy the
interface exist at every table with primitive recursive coders
(\isn{sri\_tab\_re.hgt\_ix\_ex}).  At a table with infinitely many
constants the indices are given by an existential, and the paper
prints no index terms: one statement there is that there are indices
with the interface at which the host does not derive the consistency
sentence of its checker from no hypothesis and the checker is
faithful (\isn{sri\_tab\_rev.hgt\_goedel2\_tab};
\S\ref{sec:table} names the instances at the universal table and the
consolidated tables).  \S\ref{app:tr-g2} states the form with the
consistency hypothesis as part~1 of the theorem and the forms of
this paragraph that have none as part~3.

Mechanized proofs of incompleteness theorems go back to Shankar's
proof of the first theorem~\cite{shankar94metamathematics} and
include O'Connor's proof of the first theorem~\cite{oconnor05essential}
and Paulson's proofs of both theorems~\cite{paulson15mechanised};
Popescu and Traytel give an abstract account of both theorems that is
built for reuse~\cite{popescu19formally,popescu21distilling}.  The
theorem behind \cref{thm:g2} is likewise stated once, for an
arbitrary detector list.  Its object differs from the objects of
those developments: a deeply embedded system without excluded middle,
whose own certificate semantics supplies the consistency hypothesis.

\subsection{A family of growing tables}
\label{sec:family}

Can the step from the empty table to the truth-constant table be
repeated?  It can, for every $n$ (\cref{thm:family}).
The truth-constant table has constants $\kc U$ and $\kc H$ whose
antecedents are truth and hypothesis-truth for the language of \iga,
and truth for the language of a \emph{finite table} is again one
fixed-point term.  The truth term
$\Tr$ of \S\ref{sec:bg} has clauses for the constructors of \rga.
For a finite list of constants the mechanization generates a truth
term that has, in addition, clauses for each constant $\kc k$ of the
list: bookkeeping clauses for the code of $\kc k$ applied to codes of
slots, and one value clause, by which the code of
$\ri{\kc k}{\vec s}{b}$ is true when the slot codes have values
$\vec w$ and a rule-implication of the table holds whose antecedent
is the truth of the code of the antecedent of $\kc k$ at $\vec w$ and
whose consequent is ``the code of $b$ is true''.  In the family below
this rule-implication is taken at the truth constant of the rank of
$\kc k$, with one slot, the point that states the truth of that
antecedent code (Definition~\ref{def:fam-spec}).  The truth of a coded
rule-implication is thus a rule-implication of the table itself, with
the truth of the consequent's code as its consequent.  At the empty list the generated
term is \iga's $\Tr$.

Displayed for the family below, with $P$ the variable of the body
that stands for the truth term, $\kc k$ a constant of rank $j$ and
arity $n$, and angle brackets for the points at which a truth term
is applied, the value clause reads
\[
  \frac{P\cdot\langle s_i \text{ has the value } w_i \rangle\ \ (1 \le i \le n)
        \qquad
        \ri{\kc U_j}{\,d\,}{P\cdot\langle b \text{ is true} \rangle}}
       {P\cdot\langle \text{the code of } \ri{\kc k}{\vec s}{b}
        \text{ is true} \rangle}
  \qquad
  d \;=\; \langle \text{the code of } \ante(\kc k, \vec{\bar w})
        \text{ is true} \rangle .
\]
Here $\vec s$ and $b$ are codes, and the line stands for the clause
of the body: what is above it is the content of the clause, and what
is below it is the point at which the clause makes the truth term
hold.  The display leaves out the bookkeeping by which the code below
the line is recognized as $\kc k$ applied to the slot codes $\vec s$
(Definition~\ref{def:fam-spec}, clauses~(i) and~(ii)).

The family is defined by one recursion.  Let $\Tr_0 = \Tr$.  The
table $\Tn n$ has the constants $\kc U_j$ and $\kc H_j$ for
$j \le n$, with $\kc U_j$ and $\kc H_j$ of rank $j$, and
\[
  \ante(\kc U_j, c) \;=\; \Tr_j \cdot c ,
\]
where $\Tr_{j+1}$ is the truth term generated for the constants of
$\Tn j$; $\kc H_j$ is the hypothesis-list companion of $\kc U_j$ as
in \S\ref{sec:conIGA}.  So $\Tn 0$ is the truth-constant table
$\Ttr$, and $\Tn{n+1}$ adds to $\Tn n$ a pair of constants whose
antecedents are truth for the whole language of $\Tn n$:
\[
  \Tn 0:\ \kc U_0, \kc H_0 \ \text{(truth for \iga)}
  \qquad
  \Tn 1:\ \text{adds } \kc U_1, \kc H_1 \ \text{(truth for the language of $\Tn 0$)}
  \qquad \cdots
\]
Each $\Tn n$ is a finite table without self-mention.  The paper
writes $\Sn n$ for the consistency sentence of the checker of the
host at $\Tn n$.

\begin{thm}[A family of tables; \isn{rga.stw\_step},
\isn{rga.stw\_goedel2}]
\label{thm:family}
\vp{hosts at $\Tn{n+1}$; classical}
For every $n$:
\begin{enumerate}
\item the host at $\Tn{n+1}$ derives $\Sn n$ from no hypothesis:
  $\emptyset \hst{\Tn{n+1}} \Sn n$;
\item the host at $\Tn n$ does not:
  $\emptyset \nhst{\Tn n} \Sn n$;
\item every step of the host at $\Tn n$ is a step of the host at
  $\Tn{n+1}$, so every judgment of the host at $\Tn n$ is a judgment
  of the host at $\Tn{n+1}$;
\item the checker of the host at $\Tn n$ is faithful to that host for
  closed proofs from no hypothesis, in the sense of
  \cref{lem:faithful}, and no host of the family derives $0=1$.
\end{enumerate}
\end{thm}

\pfidea
Part~1 is the fold of \S\ref{sec:conIGA} run
at a generated truth term: the host at $\Tn{n+1}$ has the truth
constants for the language of $\Tn n$ and uses them to show, node by
node, that the checker of $\Tn n$ accepts only true judgments.  The
derivation also relates, inside the host at $\Tn{n+1}$, the truth
terms of two lists of constants, by a transfer at codes that a guard
accepts, an admissible rule of that one host and not a conservation
statement between two hosts
(Appendix~\ref{app:omitted}).
Part~2 is \cref{thm:g2} at $\Tn n$; its proof does not use part~1.
The literal statements write out $\Sn n$ in full, as a checker term
at the indices of the list of constants of $\Tn n$.
The proofs of the four parts are in \S\ref{app:fam-family}: the
tables and their inclusions in \S\ref{app:fam-tables}, the step in
\S\ref{app:fam-step}, with its two premises in \S\ref{app:fam-incl}
and \S\ref{app:fam-transfer}, and part~2 in \S\ref{app:fam-g2}.

\paragraph{How to read the family.}
\Cref{thm:family} is a HOL theorem with $n$ quantified in HOL.  Its
part~1 is, for each $n$, one derivation in one host; there is no
induction on $n$ inside a host.  The theorem compares neighboring
tables only through the named sentence $\Sn n$ and the inclusion of
part~3; that the host at $\Tn m$ derives $\Sn n$ for $n < m$ follows
from the two.  ``The host at $\Tn n$ is consistent'' may be read off
$\Sn n$ only classically, through the faithfulness of part~4.

\paragraph{The union table.}
The arities, ranks and antecedents of the family do not depend on
$n$; only the set of constants does.  \lab{hol} The union of the
tables $\Tn n$, which has the constants $\kc U_j$ and $\kc H_j$ for
all $j$ with the same arities, ranks and antecedents, is therefore
again a table without self-mention over the numeral package.  Its
host is sound and does not derive $0=1$, and every judgment of the
host at each $\Tn n$ is a judgment of the host at the union.
\lab{derived, for each $n$} The host at the union derives, for every
$n$, the sentence $\Sn n$, \lab{hol} which the host at $\Tn n$ does
not derive (\isn{rga.stu\_tab}, \isn{rga.stu\_sound},
\isn{rga.stu\_consistent}, \isn{rga.stu\_incl\_entails},
\isn{rga.stu\_step}, \isn{rga.stu\_pair}).
\Cref{prop:fam-union} states the mechanized facts with their
Isabelle names.  Open are a sentence of this host that says ``for all
$n$'' and a consistency sentence of this host, for which a primitive
recursive coding of the union's antecedent function is not built
(open question~3 of \S\ref{sec:concl}; \S\ref{app:fam-not}).

The family resembles the hierarchy of iterated truth
theories, in which each theory is the truth theory of the theory
before and which corresponds to the Tarskian
hierarchy~\cite[\S 2.8]{feferman91reflecting}.  As in
\S\ref{sec:conIGA}, a step of the family adds hypotheses of a
conditional, not truth axioms.

\subsection{One table with a level slot and a bound}
\label{sec:level}

The family of \S\ref{sec:family} adds a pair of truth constants at
every step, so its systems differ by their tables.  This subsection
obtains the same pattern at \emph{one} table with two constants (the
pattern only: no embedding of its systems into the family, or of the
family into them, is shown).  The
truth constant carries a level slot, as the constant $\kc K$ of
\S\ref{sec:tables} does, and the systems that differ are not tables
but \emph{bound lists}: how high a level rule (I) may be used at.
One table also
gives something the paper does not show for the family: a statement about truth that
quantifies over the level inside the host (\S\ref{sec:open}).

\paragraph{The level table.}
\Cref{tab:level} shows the table.  The truth constant $\kc U$ takes a
level $x$ and a code $c$, and $\ri{\kc U}{x,c}{b}$ reads ``if the
sentence coded by $c$ is true at level $x$, then $b$''.  The idea is
that truth at level $x$ knows the rule-implications of $\kc U$ and
$\kc H$ at the levels below $x$.  The antecedent of $\kc U$
has two conjuncts.  The first, $\Acc_{\ltn}(x)$, says that
the level is accessible in the order of the numbers; it is the
accessibility conjunct through which the table qualifies
(Definition~\ref{def:table}).  The second, the truth atom
$\Tr^{x}\cdot c$, says that $c$ is true at level $x$.  Here $\Tr^{x}$
is a truth term for the language of this very table: it is the
generated truth term of \S\ref{sec:family} for the constants $\kc U$
and $\kc H$, with the level variable $x$ free, and its value clauses
for the rule-implications of $\kc U$ and $\kc H$ apply at levels
below $x$ only.  This is guarded self-mention, as at the constant
$\kc K$ (\S\ref{sec:four}).  The constant $\kc H$ is the
hypothesis-list companion of $\kc U$.\footnote{Every truth atom of
this subsection is truth at a level, and no rule-implication of the
level table has a truth atom alone as its antecedent.}

\begin{table}[htb]
\centering
\small
\begin{tabular}{@{}llllp{0.47\linewidth}@{}}
\toprule
Constant & Arity & Rank & Slots & Antecedent\\
\midrule
$\kc U$ & $2$ & $0$ & level $x$, code $c$
  & $\Acc_{\ltn}(x) \,\wedge\, \Tr^{x}\cdot c$: the level is accessible,
    and the sentence coded by $c$ is true at level $x$\\
$\kc H$ & $3$ & $1$ & level $x$, environment $z$, list $h$
  & every entry of the coded hypothesis list $h$ is true at level $x$
    under the coded environment $z$\\
\bottomrule
\end{tabular}
\caption{The level table $\Tlv$, a table over the numeral package.
$\Tr^{x}$ is the truth term for the language of this table, read at
level $x$.}
\label{tab:level}
\end{table}

Since $\Tr^{x}$ speaks about codes of the constants $\kc U$ and
$\kc H$, and the antecedents of $\kc U$ and $\kc H$ are built from
$\Tr^{x}$, the antecedents mention their own codes.  The circle is
closed by one coded self-substitution, the diagonal construction
familiar from G\"odel sentences; the resulting code equations are
derivations of \rga.

\paragraph{The bound parameter.}
\label{sec:bound}
The systems of this subsection differ from the hosts of the earlier
sections in one respect: rule (I) carries further premises.  A
\emph{bound list} $B$ assigns to each constant and slots a finite
list $B(\kc k, \vec t\,)$ of formulas, and the introduction rule asks
that each of them be derived before the rule-implication is
introduced:
\[
  \frac{\Gamma \ent t_i\NN \ \ (1 \le i \le n) \qquad
        \Gamma \ent \varphi \ \ (\varphi \in B(\kc k, \vec t\,)) \qquad
        \ante(\kc k, \vec t\,),\ \Gamma \ent b}
       {\Gamma \ent \ri{\kc k}{\vec t}{b}}\ (\mathrm{I}_B)
\]
Rule (E) has no such premise.  At the empty bound list, which assigns
the empty list everywhere, rule ($\mathrm{I}_B$) is rule (I).  A bound
list is thus a way to restrict, inside
one table, \emph{where} a rule-implication may be introduced, while
leaving its use untouched.  On the predecessor table a bound list
could ask, for instance, the
one formula $x \ltn \bar 5$ at the slots $x, y$: the host at $\Tpd$
and this bound list introduces $\ri{\kc{pd}}{x,y}{b}$ only where it
also derives that $x$ is below $5$.  The paper writes
\[
  \Gamma \hstb{T}{B} \varphi
\]
for derivability in the \emph{host at $T$ and $B$}, the system of
Definition~\ref{def:host} with rule ($\mathrm{I}_B$) in the place of
rule (I).  The host of Definition~\ref{def:host} is the host at the
empty bound list, and $\Gamma \hst{T} \varphi$ continues to denote
that host.

\begin{rem}[Earlier statements at a bound list]
\label{rem:bound}
\vp{classical}
Three statements of \S\ref{sec:sound} hold at every bound list $B$.
\begin{enumerate}
\item \emph{Consistency} (part~3 of \cref{thm:sound}).  At every
  table $T$ over a valued order package,
  $\emptyset \nhstb{T}{B} 0 = 1$.  A bound list only removes
  introductions, so the judgments of the host at $T$ and $B$ are
  among those of the host at $T$.
\item \emph{The inclusion of \iga} (\cref{thm:empty}).  At every table
  $T$, $\Gamma \igad c$ implies $\Gamma \hstb{T}{B} c$.
\item \emph{Soundness}, in this form: at every table $T$ over a valued
  order package, every judgment $\Gamma \hstb{T}{B} c$ with $\Gamma$
  well-formed in the extended language holds in the evaluation of the
  host at $T$ (\isn{sri\_sound.sri\_ent\_sound\_at}).
\end{enumerate}
\Cref{lem:lvldown,thm:decided,thm:saturated} hold at every bound
list as well; every other theorem, lemma, proposition and corollary of
\S\ref{sec:ri}--\S\ref{sec:family} and of \S\ref{sec:decided} that
speaks of a host is stated at the empty bound list only, completeness
(\cref{thm:complete}) and part~2 of \cref{thm:sound} among them.
\end{rem}

This subsection uses one family of bound lists, introduced next: a
numeral bound on the level slots of the level table.

\paragraph{Bounds, and a sentence for each.}
\label{sec:bounds}
For a number $a$ let $\Ba a$ be the bound list that asks, for the
constants $\kc U$ and $\kc H$ at a level slot $x$, the one formula
$x \ltn \bar a$.  The host at $\Tlv$
and $\Ba a$ may introduce a rule-implication of the table only at a
level it derives to be below $a$; it eliminates rule-implications at
any level.  The host at $\Tlv$ and the empty bound list is called the
\emph{unbounded host}, and the hosts at $\Tlv$ and the bounds
$\Ba 0, \Ba 1, \ldots$ the \emph{bounded hosts}.  For $a \le b$,
every judgment of the host at $\Tlv$ and $\Ba a$ is a judgment of the
host at $\Tlv$ and $\Ba b$; this is stated for judgments and not for
steps: the two bounds ask different formulas.  Every step
of a bounded host is a step of the unbounded host, and so every
judgment of a bounded host is a judgment of the unbounded host
(part~1 of \cref{rem:bound}).

Each bounded host has its checker, which differs from the checker of
\S\ref{sec:goedel} by a detector for the bounded introduction, and
its consistency sentence
\[
  \Cona a \;\equiv\; \forall p.\ \neg\,\mathrm{Chk}_{\Tlv,\Ba a}(p, \lceil 0 = 1\rceil) .
\]
The $\Cona a$ are ordinary closed sentences of one language.

\begin{lem}[The bounded hosts: faithful checkers, consistency;
\isn{rga.lvn\_faithful}, \isn{rga.lvn\_consistent}]
\label{lem:lvn}
\vp{classical; derivations in RGA}
For every $a$, the checker at $a$ is faithful to the host at $\Tlv$
and $\Ba a$ for closed proofs from no hypothesis, in the sense of
\cref{lem:faithful}, and that host does not derive $0=1$, by
\cref{thm:sound} in the form of \cref{rem:bound}.
\end{lem}

\S\ref{app:lvl-lvn} sketches the proof.

\begin{defi}[Admits introduction up to $n$; \isn{rga.lvnOK}]
\label{def:admits}
A bound list $B$ for $\Tlv$ \emph{admits introduction up to} $n$
when, wherever the host at $\Tlv$ and $B$ derives that a term $u$ is
a number and that $u$ is below a numeral $\bar m$ with $m \le n$, it
derives every formula that $B$ asks at a level slot $u$.
\end{defi}

\begin{lem}[Bounds that admit introduction; \isn{rga.lvp\_Con},
\isn{rga.lvbd\_OK\_iff}]
\label{lem:admits}
\vp{host at $\Tlv$ and $B$; classical}
\begin{enumerate}
\item If $B$ admits introduction up to $a+1$, then
  $\emptyset \hstb{\Tlv}{B} \Cona a$.
\item The empty bound list admits introduction up to every number.
\item The bound list $\Ba c$ admits introduction up to $n$ if and
  only if $n \le c$.
\end{enumerate}
\end{lem}

\S\ref{app:lvl-admits} sketches the proofs of parts~2 and~3, and
\S\ref{app:lvl-con} the derivation of part~1.  The ``only if''
direction of part~3, the failure above $c$, rests on the consistency
of the bounded host (\cref{lem:lvn}).

\begin{thm}[Consistency sentences along the bounds;
\isn{rga.lvn\_cross\_iff}, \isn{rga.lvp\_Con0}]
\label{thm:lane}
\vp{hosts at $\Tlv$; classical}
For all numbers $a$ and $b$:
\begin{enumerate}
\item $\emptyset \hstb{\Tlv}{\Ba b} \Cona a$ if and only if $a < b$;
\item in particular, for $a < b$, the host at the bound $\Ba b$
  derives $\Cona a$ and the host at the bound $\Ba a$ does not;
\item the unbounded host derives every one of these sentences:
  $\emptyset \hst{\Tlv} \Cona a$.
\end{enumerate}
\end{thm}
\isastmt{lvn-cross-iff}

The literal statement of part~1 shows the pattern of every statement
about a concrete table: the host's relation is printed with its five
parameters, here the constants $\{10, 11\}$, the arities, the
antecedents, the fixed-point rule and the bound list
$\mathit{lvnB}~b$; then come the context $\emptyset$ and the sentence
$\mathit{lvnCon}~a$, and the whole is equated with $a < b$.

\pfidea
The ``if'' direction of part~1 is a family of derivations, one for
each pair $a < b$.  One derivation of $\Cona a$ works at every bound
list that admits introduction up to $a+1$ (\cref{lem:admits},
part~1); $\Ba b$ does when $a < b$, and the empty bound list always
does, which gives part~3.  The ``only if''
direction is classical: it is second incompleteness at each bound,
by the generic theorem behind \cref{thm:g2}, together with the
inclusion of judgments from a smaller bound into a larger one.
\S\ref{app:lvl-lane} sketches the proof.

\medskip
As in \S\ref{sec:family}, the numbers $a$ and $b$ are quantified in
HOL.  The table $\Tlv$ is a finite table over
the numeral package, so \cref{thm:g2} applies to the unbounded host:
it derives every sentence $\Cona a$ and does not derive the
consistency sentence $\mathit{Con}_{\Tlv}$ of its own checker
(\isn{rga.lo4\_not\_Con0}).

\subsection{Truth-in and truth-out at an open level}
\label{sec:open}

In the family and along the bounds, the statements about consistency
sentences are indexed in HOL.  At the level table
a statement about truth
quantifies \emph{inside} the host over the level at which truth is
taken: the two halves of
``$x$ is true at level $w$ if and only if the sentence saying so is
true at level $w$'', the form in which a user moves a statement into
and out of the truth predicate.  Let $g(w,x)$ be the code of the
sentence ``the level-$w$ truth term applied to $x$ has value $1$''.
Consider the two sentences
\begin{align*}
  \Tin  &\;\equiv\; \forall w.\,\forall x.\ \ri{\kc U}{w, x}{\Tr^{w}\cdot g(w,x)},\\
  \Tout &\;\equiv\; \forall w.\,\forall x.\ \ri{\kc U}{w, g(w,x)}{\Tr^{w}\cdot x}.
\end{align*}
Unfolding the antecedent of $\kc U$, the sentence $\Tin$ says: for
all numbers $w$ and $x$, from ``$w$ is accessible and $x$ is true at
level $w$'' conclude that the sentence ``$x$ is true at level $w$''
is itself true at level $w$.  The sentence $\Tout$ is the converse
direction.

\begin{thm}[Truth-in and truth-out; \isn{rga.lvw\_Sin},
\isn{rga.lvw\_Sout}]
\label{thm:open}
\vp{host at $\Tlv$}
In every context $\Gamma$ that is
well-formed in the language of $\Tlv$, the unbounded host at $\Tlv$ derives
both sentences: $\Gamma \hst{\Tlv} \Tin$ and
$\Gamma \hst{\Tlv} \Tout$.
\end{thm}

Here $w$ and $x$ are bound by quantifiers of the host, and $\Gamma$
is quantified in HOL.  The level is the same on both sides of each
sentence, and the points are codes built from numerals: the two
sentences move nothing between different levels.  Read as statements
about a truth predicate, the two sentences iterate truth inside one
level: the sentence that $\Tin$ shows true at level $w$ says of $x$
that it is true at the same level $w$, so neither sentence is a step
up a hierarchy of levels.  They are two single sentences, with $w$ and $x$
ranging over every number and the statement of truth given by the one
code $g(w,x)$; they are not a schema
$\varphi \leftrightarrow \Tr\ulcorner\varphi\urcorner$ over the
formulas of the language.  Between levels the
development has inclusions in the form of derived rules, from truth
at a level term that the host derives to be below a numeral $\bar b$
to truth at the level $\bar b$ (\isn{lvg0.lcx\_incl}, at every
comparison term with the order laws that \S\ref{sec:lanecnf} lists, and at
every bound list whose formulas the host derives at the levels it
derives to be below $\bar b$); the paper derives no sentence of a
host that states such an inclusion.  And the
bound list is empty: at a nonempty bound list the two sentences are
not known to be derivable in this unbounded form.
\S\ref{app:lvl-open} sketches the proof of the theorem.

\S\ref{sec:lanecnf} states the two sentences at the notation order.

\begin{prop}[Bounded forms; \isn{rga.lvw\_SinB}, \isn{rga.lvw\_SoutB}]
\label{prop:openB}
\vp{hosts at $\Tlv$}
Let $\Tin_b$ and $\Tout_b$ be the two sentences with the level
quantifier bounded by a numeral, in the form
$\forall w.\ w \ltn \bar b \to \forall x.\ (\cdots)$.  In every
well-formed context, the host at
$\Tlv$ and a bound list that admits introduction up to $b$ derives
$\Tin_b$ and $\Tout_b$; in particular the host at $\Ba c$ does for
$b \le c$.  At every bound list and every well-formed context $\Gamma$, if the
host derives $\Tin$ at $\Gamma$ then it derives $\Tin_b$ at $\Gamma$,
and likewise for $\Tout$.
\end{prop}

\S\ref{app:lvl-openB} sketches the proof.

\subsection{Bounds along a notation order}
\label{sec:lanecnf}

The bounds of \S\ref{sec:level} are numerals, compared in the order
of the numbers.  This subsection replaces that order by a notation
order, the order of the codes of Cantor normal forms, and obtains the
equivalence of \cref{thm:lane} for it, at all numbers.  A bound is
then a code, and the code of $\omega$, for one, has the code of
every natural number below it.  No statement of the subsection is
about the order type of the notation order or of a segment of it:
the codes of $\omega$ and of $\omega + 1$ enter as numbers, with
their places in the comparison of the codes.  The
statements below are about named consistency sentences of one table,
as before; \S\ref{sec:classes} turns to classes that are named at
levels.

\paragraph{The order.}
\vp{classical; derivations in RGA}
A \emph{Cantor normal form} is a notation built from $0$ by the
operation $\omega^{s} + t$; the development codes these notations as
numbers.  Write $\cdn{n}$, $\cdn{\omega}$ and $\cdn{\omega+1}$ for
the codes of the normal forms of a natural number $n$, of $\omega$
and of $\omega + 1$.  A primitive recursive test says whether a
number is the code of a normal form, and a primitive recursive
comparison orders the codes.  Not every number is a code: the number
$2$ is not (\isn{rga.lcd\_two\_noncode}).  The \emph{projection}
sends a code to itself and every other number to $0$, the code of
the normal form $0$ (\isn{rga.sri\_cnfP}).  For numbers $a$ and $b$,
write
\[
  a \ltcr b
\]
when the projection of $a$ is below the projection of $b$ in the
comparison of the codes (\isn{rga.sri\_cnf\_lt}); say then that $a$
is \emph{below $b$ in the notation order}.  The relation is defined
on all numbers, and a number that is not a code is read as $0$.
This convention holds throughout the present subsection and
\S\ref{sec:classes}: where a statement names a number $a$ or $b$, it
is any number, and no statement has the premise that a number is a
code.
Nothing is below $0$ (\isn{rga.sri\_cnf\_lt\_zero}), and so nothing
is below a number that is not a code; for instance $u \ltcr 2$ holds for no $u$
(\isn{rga.lcd\_two\_nothing\_below}).  The relation $\ltcr$ is a
relation of HOL.  Its counterpart in the systems is the closed term
$\ltc$ of \rga's language that computes the same comparison at the
projections (\isn{rga.sri\_cnfR}); this is the order of Cantor normal
form codes that the consolidated table of \S\ref{sec:table} assigns.
The two are connected by the laws of the next paragraph: for
instance, where $a \ltcr b$ holds, \rga derives
$\bar a \ltc \bar b$.  Two computations in HOL place the codes named
above: $\cdn{n} \ltcr \cdn{\omega}$ for every natural number $n$
(\isn{rga.lcd\_fin\_lt\_om}), and $\cdn{\omega} \ltcr \cdn{\omega+1}$
(\isn{rga.lcd\_om\_lt\_om1}).

\paragraph{The comparison as a parameter.}
The construction of \S\ref{sec:level} mentions the order of the
numbers at three places: in the accessibility conjunct of the
antecedent of $\kc U$, in the guard ``at levels below $x$'' of the
truth term, and in the formula $x \ltn \bar a$ that the bound list
$\Ba a$ asks.  In the development each of the three takes a
\emph{comparison term} as a parameter: a closed term $R$ of \rga's
language with two arguments, together with a relation on the numbers
that serves as its reading.  The table, its diagonal codes, the bound
lists, the checkers and their consistency sentences are defined once,
at a comparison term, and the facts about them are proved once, from
laws of the comparison.  The laws are of four kinds.
\begin{itemize}
\item \emph{Order laws} (the locale \isn{lvg0}): $R$ is closed and
  well-formed, and no node of it has more than two arguments (a
  condition of the coding); in \rga, from
  $w\NN$ and $R\,w\,\bar 0$ every well-formed formula follows; $R$ is
  transitive in \rga at terms derived to be numbers; and for numbers
  $i$ and $j$ related by the reading, \rga derives
  $R\,\bar\imath\,\bar\jmath$.
\item \emph{Body and literal laws} (the locale \isn{lvg}): $R$ has a
  body that \rga decides at numbers, and in \rga the truth term $\Tr$
  of \S\ref{sec:conIGA} reads the code of a comparison $R\,u\,w$ at
  numbers $u$, $w$ with the value $1$ where the comparison is derived
  and with the value $0$ where the negation of its body is derived.
\item \emph{Decidedness} (the locale \isn{lvgb}): in \rga,
  $(R\,u\,w)\BB$ for all terms $u$, $w$ derived to be numbers.
\item \emph{Accessibility} (\isn{rga.lvgAccLaw}): in every host of
  every table, at every bound list, each well-formed term that the
  host derives to be a number is accessible along $R$.
\end{itemize}
\vp{classical}
That a given comparison term has these laws is a theorem of HOL;
each law is a statement about derivations of \rga, or of the hosts.
Two comparison terms are shown to have them, the two below; the
paper states no instance at the other notation orders of
\S\ref{sec:acc}.  The numeral comparison
$\ltn$ has all four (\isn{rga.lvg0\_num}, \isn{rga.lvg\_num},
\isn{rga.lvgb\_num}, \isn{rga.lvgAccLaw\_num}), and at $\ltn$ the
construction is that of \S\ref{sec:level}: the checker and the
sentence $\Cona a$ are the instances of the parametric ones
(\isn{rga.lvnL\_lvg}, \isn{rga.lvnCon\_lvg}).  The comparison $\ltc$
of the codes, with the reading $\ltcr$, has all four as well
(\isn{rga.lcd\_lvg0}, \isn{rga.lcd\_lvg}, \isn{rga.lcd\_lvgb},
\isn{rga.lcd\_accLaw}).

\paragraph{The table and the bounds at the notation order.}
Let $\Tlc$ be the level table at the comparison $\ltc$: the table of
\cref{tab:level} with $\Acc_{\ltc}(x)$ as the accessibility conjunct
and with the value clauses for the rule-implications of $\kc U$ and
$\kc H$ applying at the levels that are below $x$ along $\ltc$.  It
is a table over the order package of the codes
(\isn{rga.lcd\_tab}), and that package is valued
(\isn{rga.sri\_cnf\_ordv}), so the statements of \cref{rem:bound}
hold of its hosts.  For a number $b$ let $\Bc b$ be the bound list
that asks, for the constants $\kc U$ and $\kc H$ at a level slot $x$,
the one formula $x \ltc \bar b$ (\isn{rga.lvgB}), and let
\[
  \Conc a \;\equiv\; \forall p.\ \neg\,\mathrm{Chk}_{\Tlc,\Bc a}(p, \lceil 0 = 1\rceil)
\]
be the consistency sentence of the checker of the host at $\Tlc$ and
$\Bc a$ (\isn{rga.lvgCon}); the paper calls it the \emph{consistency
sentence of level $a$}.  As in \S\ref{sec:bounds}, the host at $\Tlc$ and the
empty bound list is the \emph{unbounded host} of this table.

\vp{classical; derivations in RGA}
For every number $a$, the checker at $a$ is faithful to the host at
$\Tlc$ and $\Bc a$ for closed proofs from no hypothesis, in the
sense of \cref{lem:faithful} (\isn{rga.lcd\_faithful}), and that
host does not derive $0 = 1$ (\isn{rga.lcd\_consistent}).  These are
the two statements of \cref{lem:lvn} at the notation order.

\begin{thm}[Consistency sentences along the notation order;
\isn{rga.lcx\_cross\_iff}, \isn{rga.lcd\_Con0}]
\label{thm:lanecnf}
\vp{hosts at $\Tlc$; classical; the derivability halves are
derivations in the hosts}
For all numbers $a$ and $b$:
\begin{enumerate}
\item $\emptyset \hstb{\Tlc}{\Bc b} \Conc a$ if and only if
  $a \ltcr b$: the host at $\Tlc$, whose introductions of the
  rule-implications of $\kc U$ and $\kc H$ also use ``the level slot
  is below $b$'', derives from no hypothesis the consistency sentence
  of the checker for the same host bounded at $a$ exactly when $a$ is
  below $b$ in the notation order;
\item in particular, for $a \ltcr b$, the host at the bound $\Bc b$
  derives $\Conc a$ and the host at the bound $\Bc a$ does not
  (\isn{rga.lcx\_cross\_pair});
\item the unbounded host derives every one of these sentences:
  $\emptyset \hst{\Tlc} \Conc a$, for every number $a$.
\end{enumerate}
\end{thm}
\isastmt{lcx-cross-iff}

The literal statement has the form of \isn{lvn\_cross\_iff} after
\cref{thm:lane}, with the comparison \isn{sri\_cnfR} as the argument
of the antecedent function, of the bound list and of the sentence,
and with \isn{sri\_cnf\_lt}~$a$~$b$ in the place of $a < b$.  As in
\S\ref{sec:level}, the numbers $a$ and $b$ are quantified in HOL.

Three cases of part~1 are worth reading off.  If $b$ is $0$ or is
not a code, nothing is below $b$ (\isn{rga.sri\_cnf\_lt\_zero} at the
projection of $b$), and the host at $\Bc b$ derives
none of the sentences $\Conc a$; the host at $\Bc 2$ is an
instance.  If $a = b$, the right-hand side
fails, since no number is below itself
(\isn{rga.sri\_cnf\_lt\_irrefl}), and the left-hand side fails by
second incompleteness at the bound (\isn{rga.lcd\_not\_Con}).  And if $a$ is not a code, $a$ is
read as $0$ on the right-hand side, while $\Conc a$ on the left-hand
side remains the consistency sentence of the checker at the bound
list $\Bc a$; by part~3 the unbounded host derives $\Conc 2$, for
instance.  The equivalence thus does not rest on its arguments
being codes.

\pfidea
The ``if'' direction of part~1 is a family of derivations, one for
each pair $a \ltcr b$, and it is an instance of a theorem about every
comparison term that has the laws above:
\isastmtLoc{lcx-cross+1}
In it \isn{Ltv} is the reading and \isn{Dv} the body of the
comparison term \isn{Rv}.  At the numeral comparison the same
theorem states the ``if'' direction of \cref{thm:lane}, which is
thereby proved a second time (the development compares the two
statements).  The derivation behind it differs from that of
\S\ref{sec:level} in one respect that matters at a code such as
$\cdn{\omega}$: it does not split ``$w$ is below $\bar a$'' into the
cases of the numerals below $a$.  It works with the truth term at an
open level $w$ under the hypothesis that $w$ is below $\bar a$, and
it uses the decidedness law where it opens that hypothesis.  Part~3
is a derivation of the same shape at the empty bound list.  The ``only if''
direction is classical.  For numbers with $a \not\ltcr b$, \rga
derives $u \ltc \bar a$ from $u\NN$ and $u \ltc \bar b$
(\isn{rga.lcx\_cnf\_NI}); so every judgment of the host at $\Bc b$ is
a judgment of the host at $\Bc a$, and second incompleteness at the
bound $\Bc a$, by the generic theorem behind \cref{thm:g2} and the
consistency of the bounded host, excludes $\Conc a$.
\S\ref{app:lvl-cnf} sketches the proof.

\paragraph{Inclusion between bounds.}
\vp{classical}
For numbers $b$ and $c$ with $b = c$ or $b \ltcr c$, every judgment
of the host at $\Tlc$ and $\Bc b$, at every context, is a judgment of
the host at $\Tlc$ and $\Bc c$ (\isn{rga.lcd\_incl\_le}):
\isastmt{lcd-incl-le}
This is the inclusion of \S\ref{sec:level} for $a \le b$ at the
notation order.  It is an inclusion of derivable judgments, and it
is not a sentence of a host.

\paragraph{The codes of $\omega$ and of $\omega + 1$.}
\vp{classical; the derivability halves are derivations in the hosts}
Part~2 of \cref{thm:lanecnf} has two instances at the codes placed
above, each stated with the faithfulness of the checker concerned
(\isn{rga.lcx\_cross\_pair\_fin\_om},
\isn{rga.lcx\_cross\_pair\_om\_om1}).
\begin{itemize}
\item The host at the bound $\Bc{\cdn{\omega+1}}$ derives
  $\Conc{\cdn{\omega}}$, and the host at the bound
  $\Bc{\cdn{\omega}}$ does not.  With the inclusion between these two
  bounds (\isn{rga.lcd\_incl\_om\_om1}), the judgments from no hypothesis of the host at
  $\Bc{\cdn{\omega}}$ are a proper subset of those of the host at
  $\Bc{\cdn{\omega+1}}$, and the sentence $\Conc{\cdn{\omega}}$
  separates them (\isn{rga.lcd\_proper\_om\_om1}, with the inclusion
  at every context; as a proper inclusion of the two sets of
  judgments from no hypothesis,
  \isn{rga.lcd\_proper\_om\_om1\_set}).\footnote{These two facts
  have no faithfulness conjunct; the faithfulness of the checker at
  $\cdn{\omega}$ is a conjunct of
  \isn{rga.lcx\_cross\_pair\_om\_om1}.}
\item For each natural number $n$, the host at the bound
  $\Bc{\cdn{\omega}}$ derives $\Conc{\cdn{n}}$, and the host at the
  bound $\Bc{\cdn{n}}$ does not, one derivation for each $n$.
\end{itemize}
The first instance reads, with the two codes written as the
development writes them:
\isastmt{lcx-cross-pair-om-om1}
The result at $\omega$ and $\omega + 1$ is a separation of two hosts
by one consistency sentence.

One further pair of facts shows the bound at work at a single
introduction.  The host at the bound $\Bc{\cdn{\omega+1}}$ derives
from no hypothesis a rule-implication of $\kc U$ whose level slot is
the numeral of $\cdn{\omega}$ (\isn{rga.lcd\_fire\_om1}; a
derivation in that host).  No valid proof list of the host at the
bound $\Bc{\cdn{\omega}}$ holds the bound premise of that
introduction at the empty context (\isn{rga.lcd\_om\_no\_bnd};
classical).  Whether the host at
$\Bc{\cdn{\omega}}$ derives that rule-implication by another route
is not shown.

\paragraph{Accessibility and induction along the order.}
\vp{classical; derivations in the hosts}
Every host of every table derives that each well-formed number term
is accessible along the comparison $\ltc$; this is the accessibility
law at the notation order (\isn{rga.lcd\_accLaw}), and it comes from
a derivation of \iga, embedded in the host
(\isn{sgf\_host.sgc\_acc\_cnf}).  The skeleton of the induction over
levels (\isn{lvg0.lbm\_skelg}) takes the accessibility of the level
and the step of the induction as premises, and the law supplies the
first.  The two together give the host's fixed-point induction along
that order for every closed motive of the table's language, which
may contain the leveled truth constant $\kc U$: at every bound list
and every well-formed context, from the step of the induction the
host at $\Tlc$ derives the motive at every well-formed term that it
derives to be a number (\isn{rga.lcd\_ind}; at a comparison term with
the order laws, with the accessibility law as a premise,
\isn{lvg0.lcz\_indg}).  The step is a premise in HOL.

\paragraph{Truth-in and truth-out at the notation order.}
\vp{derivations in the unbounded hosts}
The two sentences of \cref{thm:open} have the same
form at every comparison term $R$ with the order laws and the body
and literal laws, with $\Acc_R(w)$ as the
accessibility conjunct of the antecedents, and the unbounded host of
the level table at $R$ derives them in every well-formed context
(\isn{lvg.lvw\_Sing}, \isn{lvg.lvw\_Soutg}).  At the notation order,
the unbounded host at $\Tlc$ thus derives the two sentences
(\isn{rga.lcd\_Sin}, \isn{rga.lcd\_Sout}), with quantifiers that
range over every number, a code or not.  The first part of
\cref{prop:openB} has a counterpart at codes too, the bounded
sentences at a number $b$ derived by the host at $\Bc c$ for $b = c$
or $b \ltcr c$ (\isn{rga.lcd\_SinB\_B}, \isn{rga.lcd\_SoutB\_B});
the paper does not use it.

\subsection{Level classes: membership as truth at a level}
\label{sec:classes}

The consistency sentences of \S\ref{sec:level} and
\S\ref{sec:lanecnf} use the leveled truth constant $\kc U$ in one
way: truth at a level is what a consistency derivation folds over.
This subsection uses it in a second way.  A \emph{class} is named by
two things, a level and the code of a formula with one free variable,
and a number is a \emph{member} of the class when the level is
accessible and the formula is true of the number at that level.
Membership is thus a formula of the host, an antecedent of $\kc U$,
and no new constant and no new rule is involved.  The name of a class
is itself a number, so a class can be a member of a class; and truth
at a level covers the rule-implications of $\kc U$ at lower levels,
so a formula that is read at a level can speak of membership in the
classes named at lower levels.  The three propositions of this
subsection say what the hosts derive of one family of such classes,
the \emph{level classes}, which are named at each level by one fixed
formula, the set predicate $\Setz$ defined below.
\Cref{prop:classmem} gives membership facts: the level class at a
level $u$ is a member of the level class at each closed level that
the host derives to be above $u$.  \Cref{prop:classall} states these
memberships at one upper level as a single sentence of the host,
quantified over the lower level.  \Cref{prop:classset} says that the
host derives the set predicate of every level class, and that from
the membership of a level class in itself it derives $0=1$, a
statement of foundation.  For a reader who comes for truth and
consistency sentences, the point is that the same device, truth at a
level with guarded reference to lower levels, also carries statements
about classes that a host itself derives: memberships of lower
classes in higher ones, one sentence that quantifies over the lower
level, and foundation as a rule-implication to $0=1$.

The propositions have limits, which are stated with them and
collected here.  They are statements about unbounded hosts (at
$\Tlv$ and at $\Tlc$, and for \cref{prop:classall} and
\cref{prop:classset} at the level table of any comparison term with
the laws stated there); the paper states nothing about level classes
in a bounded host.  Each upper level is a numeral, and no sentence of a
host quantifies over the upper level.  No converse of a membership is
stated, and no negation of a membership.  Membership in a level
class, which is truth at a level, and the derivability of the set
predicate of a level class are two different statements and are kept
apart.  And nothing is said about the level class at $\cdn{\omega}$
as a union or a limit of the level classes below it, or about an
order type.

\paragraph{A class of a lower level as a member of a class of a higher level.}
\label{sec:classmem}
The definitions come first.\footnote{The
definitions are those of the session \isn{SIGA\_TC0}, which treats
such classes at the numeral order.  The propositions state results
of two sessions over it that take the comparison as a parameter
(\isn{SIGA\_TC0\_Mem}, \isn{SIGA\_TC0\_Set}); part~4 of
\cref{prop:classset} is a result of a further session over these
(\isn{SIGA\_Leveled\_Close}).}

For terms $u$ and $c$, the \emph{class name} $\cln{u}{c}$ is the
code of the pair of $u$ and $c$ under the tag $1$
(\isn{rga.tc0\_tc\_def}); the term $u$ is read as a level and $c$ as
the code of a formula with one free variable, the \emph{body} of the
class.  For terms $c$ and $y$, the \emph{point} $\clp{c}{y}$ is the
code that says ``the formula coded by $c$, with the numeral of $y$ in
the place of its variable, has the value $1$''
(\isn{rga.tc0\_W\_def}); a point of this form is what the second slot
of $\kc U$ holds.  The formula \emph{$y$ is a member of
$\cln{u}{c}$} is the antecedent of $\kc U$ at the slots $u$ and
$\clp{c}{y}$,
\[
  \Acc_R(u) \,\wedge\, \Tr^{u}\cdot(\clp{c}{y}) ,
\]
where $R$ is the comparison term of the table: the level $u$ is
accessible, and the body holds of $y$ at the level $u$.  Membership in a class is thus read at
the level in the name of that class.  The predicate
\[
  \Setz \;\equiv\; \fix\,\bigl(\lambda X.\,\lambda a.\ a = 0 \;\vee\;
    \exists u\,c.\ (a = \cln{u}{c} \,\wedge\,
    \forall y\,w.\ \neg(w = \clp{c}{y}) \vee
    \ri{\kc U}{u, w}{X\cdot y})\bigr)
\]
(\isn{rga.tc0\_Set\_def}, \isn{rga.tc0\_Phi0\_def}; the literal
definitions are printed in \S\ref{app:lvl-cnf}) has a body with two
clauses: $a$ is $0$, or
$a$ is a class name $\cln{u}{c}$ and, for every $y$, there is a
rule-implication of $\kc U$ from the membership of $y$ in that class
to $X$ at $y$.  The second clause is thus a rule-implication at each
member, not the truth of $X$ at every member: the antecedent of
$\kc U$ at the slots $u$ and $\clp{c}{y}$ is the membership of
$y$.  Let $\cset$ be
the numeral of the code of $\Setz$ at a variable
(\isn{rga.tc0\_cS\_def}), and for a term $u$ let
\[
  \Vl{u} \;\equiv\; \cln{u}{\cset}
\]
be the \emph{level class at $u$}: the class named at the level $u$
by the body $\Setz$.  For a number $b$, the formula \emph{$\Vl{u}$ is
a member of $\Vl{\bar b}$} is then
$\Acc_R(\bar b) \wedge \Tr^{\bar b}\cdot(\clp{\cset}{\Vl{u}})$: the
level $\bar b$ is accessible, and $\Setz$ at the name of the level
class at $u$ has the value $1$ at the level $b$.

\begin{prop}[A lower level class is a member of a higher one;
\isn{lvg.tcm\_mem}, \isn{rga.tcm\_mem\_cnf}]
\label{prop:classmem}
\vp{derived, in the unbounded hosts at $\Tlv$ and $\Tlc$}
Let $T$ be $\Tlv$ with $R$ the comparison $\ltn$, or $\Tlc$ with $R$
the comparison $\ltc$.  Let $b$ be a number, $\Gamma$ a context that
is well-formed in the language of $T$, and $u$ a well-formed term of
\rga's language, which may have free variables.  If
$\Gamma \hst{T} u\NN$ and $\Gamma \hst{T} u \mathrel{R} \bar b$, then
\[
  \Gamma \hst{T}\; \Acc_R(\bar b) \,\wedge\,
     \Tr^{\bar b}\cdot(\clp{\cset}{\Vl{u}}) ,
\]
that is, the unbounded host at $T$ derives that the level class at
$u$ is a member of the level class at $\bar b$.
\end{prop}
\isastmt{tcm-mem-cnf}

The printed statement is the one at $\Tlc$.  Its last line is the
antecedent of the constant $10$, which is $\kc U$, at the two slots
$\bar b$ and $\clp{\cset}{\Vl{u}}$, in the development's names
\isn{tc0\_W}, \isn{tc0\_cS} and \isn{tc0\_tc}; the bound list of the
host is the empty one.  The statement at $\Tlv$ is
\isn{rga.tcm\_mem\_num}.  The two statements are instances of one
theorem about every comparison term that has the order laws, the body
and literal laws and the accessibility law (\isn{lvg.tcm\_mem}); the
decidedness law is not among the premises of that theorem.  The
number $b$ and the context $\Gamma$ are quantified in HOL, and $u$ is
a term: the statement is uniform in the lower level, which may be a
variable that $\Gamma$ places below $\bar b$, and is one statement
for each closed upper level.  Of the two conjuncts, the first comes
from the accessibility law alone, and the second is the truth at the
level $b$.

\vp{derivations in the unbounded host at $\Tlc$}
At the codes placed in \S\ref{sec:lanecnf}, the proposition has three instances at
$\Tlc$, at every context that is well-formed in the language of
$\Tlc$.
\begin{itemize}
\item For every well-formed term $u$ of \rga's language that the
  unbounded host derives to be a number and to be below the numeral
  of $\cdn{\omega}$ along $\ltc$, the unbounded host derives that
  $\Vl{u}$ is a member of the level class at $\cdn{\omega}$,
  uniformly in $u$ (\isn{rga.tcm\_mem\_om}).
\item For each natural number $n$, the unbounded host derives that
  the level class at $\cdn{n}$ is a member of the level class at
  $\cdn{\omega}$ (\isn{rga.tcm\_mem\_fin\_om}).  There is one
  derivation for each $n$.
\item The unbounded host derives that the level class at
  $\cdn{\omega}$ is a member of the level class at $\cdn{\omega+1}$
  (\isn{rga.tcm\_mem\_om\_om1}).
\end{itemize}
The general theorem has the comparison $u \mathrel{R} \bar b$ as a
premise.  In the first, uniform instance it is a hypothesis on $u$.
The second and third instances supply it by derivations of \rga at
the numerals of these codes, $\cdn{n} \ltc \cdn{\omega}$ and
$\cdn{\omega} \ltc \cdn{\omega+1}$ (\isn{rga.lcd\_fin\_lt\_omR},
\isn{rga.lcd\_om\_lt\_om1R}), the counterparts in \rga of the two
computations in HOL that place the codes.  Beyond these comparisons
the proof uses of $\omega$ only that its code is a number, and
nothing is said about the level class at $\cdn{\omega}$ as a union
or a limit of the level classes at the codes $\cdn{n}$.

\pfidea
The second conjunct is an introduction of truth at the level $b$ for
the sentence $\Setz(\Vl{u})$, by a derived rule of truth-in for the
code of $\Setz$ at a class name (not a truth-in at a level for
arbitrary codes) that has the step for the rule-implication as a premise
(\isn{c3x\_trc.tc0\_tin\_cxc}).  The clause of $\Setz$ to be shown true
at the level $b$ is the rule-implication of $\kc U$ at the level
slot $u$ that leads from the membership of a number $y$ in $\Vl{u}$
to $\Setz(y)$.  The truth term at the level $b$ has a value clause
for a rule-implication of $\kc U$ at a level slot below $\bar b$,
and the premise $u \mathrel{R} \bar b$ supplies the side literal of
that clause.  The clause then asks that $\Setz(y)$ be true at the
level $b$ wherever $y$ is a member of $\Vl{u}$.  Membership of $y$ in
$\Vl{u}$ contains the truth of $\Setz(y)$ at the level $u$, and the
inclusion from truth at a level term below $\bar b$ into truth at
the level $\bar b$ (\isn{lvg0.lcx\_incl}, the derived rule named in
\S\ref{sec:open}, at the empty bound list) carries that truth atom
to the level $b$.  \S\ref{app:lvl-cnf} names the facts used.

\paragraph{One sentence of the host over the lower level.}
\label{sec:classall}
\Cref{prop:classmem} is a family of derivations: one for each term
$u$ and each context in which the host derives $u$ to be below
$\bar b$.  With the decidedness law, the host states the whole family
at one upper level as one sentence.

\begin{prop}[The lower level classes are members, in one sentence;
\isn{lvg.tcs\_mem\_all}, \isn{rga.tcs\_mem\_all\_om}]
\label{prop:classall}
\vp{derived, in the unbounded host at a level table}
Let $R$ be a comparison term with the four kinds of laws of
\S\ref{sec:lanecnf}: the order laws, the body and literal laws, decidedness
and accessibility.  Let $T$ be the level table at $R$, let $b$ be a
number and let $\Gamma$ be a context that is well-formed in the
language of $T$.  Then
\[
  \Gamma \hst{T}\; \forall v.\ (v \mathrel{R} \bar b) \to
     \bigl(\Acc_R(\bar b) \,\wedge\,
     \Tr^{\bar b}\cdot(\clp{\cset}{\Vl{v}})\bigr) ,
\]
that is, the unbounded host at $T$ derives the one sentence ``for
every $v$, if $v$ is below $\bar b$, then the level class at $v$ is a
member of the level class at $\bar b$''.  In particular the unbounded
host at $\Tlc$ derives this sentence at $b = \cdn{\omega}$.
\end{prop}
\isastmt{tcs-mem-all-om}

The printed statement is the instance at $\Tlc$ and
$b = \cdn{\omega}$, which is the instance that the development names.
In it the quantifier is the universal quantifier of the host, over
the numbers; the arrow is the implication of \rga; and the consequent
is the antecedent of $\kc U$ at the slots $\bar b$ and
$\clp{\cset}{\Vl{v}}$, the membership formula of
\cref{prop:classmem} with the variable $v$ as the lower level.  The
number $b$ and the context $\Gamma$ are quantified in HOL.  The
sentence thus quantifies over the lower level only, and there is one
sentence for each closed upper level; no sentence of a host here
quantifies over the upper level or over both.  No converse is
stated: the paper does not say that every member of the level class
at $\bar b$ is a level class at a level below $\bar b$.  The numeral comparison $\ltn$
has the four kinds of laws as well, so the general theorem
(\isn{lvg.tcs\_mem\_all}) applies at $\Tlv$; the development names
no instance there.

\vp{derivations in \rga and in the unbounded host at $\Tlc$}
At $\Tlc$ the sentence is to be read with the convention of the
notation order in mind.  The comparison $\ltc$ reads a number that
is not a code as $0$, and $0$ is below $\cdn{\omega}$.  For every
number $k$ that fails the test of the codes, \rga derives
$\bar k \ltc \overline{\cdn{\omega}}$
(\isn{rga.tcs\_noncode\_lt\_om}; the number $2$ is an instance).  The
quantifier of the sentence at $\cdn{\omega}$ therefore ranges over
the numbers that pass the test of the codes and are below
$\cdn{\omega}$, and also over every number that is not a code.  A
second, guarded sentence restricts the range to the first of these
two kinds: the unbounded host at $\Tlc$ derives
\[
  \forall v.\ \bigl(\neg(\mathrm{isCNF}(v) = 0) \,\wedge\,
     v \ltc \overline{\cdn{\omega}}\bigr) \to
     \bigl(\Acc_{\ltc}(\overline{\cdn{\omega}}) \,\wedge\,
     \Tr^{\overline{\cdn{\omega}}}\cdot(\clp{\cset}{\Vl{v}})\bigr)
\]
(\isn{rga.tcs\_mem\_all\_omV}), where $\mathrm{isCNF}$ is the test of
the codes, with the value $0$ at a number that is not a code.  The
guarded sentence is an instance of a general form with a guard that
\rga decides at every number (\isn{lvg.tcs\_mem\_allG}).

\pfidea
Three rules of the host are applied around \cref{prop:classmem}.  The
universal quantifier is introduced at a well-formed term $w$ that an
extended context derives to be a number.  The comparison
$w \mathrel{R} \bar b$ is decided, by the decidedness law, so the
implication is introduced by the rule for a decided antecedent.
Under the hypothesis $w \mathrel{R} \bar b$, \cref{prop:classmem} at
$u = w$ gives the consequent.  \S\ref{app:lvl-cnf} names the facts.

\paragraph{The set predicate and foundation at the level classes.}
\label{sec:classset}
Membership in \cref{prop:classmem,prop:classall} is accessibility of
$\bar b$ together with truth at the level $b$: $\Setz$ at the name
$\Vl{u}$ has the value $1$ there.  A second statement about a level class is of another
kind: the host derives the formula $\Setz(\Vl{u})$ itself.  The two
statements are different, and this paper keeps them apart.  It says
\emph{the host derives $\Setz$ of the level class at $u$} for the
second statement, and it uses the word \emph{member} for the first
statement only; part~1 of the proposition below is not read as a
statement of truth at a level.

\begin{prop}[The set predicate and foundation at the level classes;
\isn{lvg.tc0\_V\_laneg}, \isn{lvg.tcs\_self\_bot}]
\label{prop:classset}
\vp{derived, in the unbounded host at a level table}
Let $R$ be a comparison term with the order laws and the body and
literal laws, let $T$ be the level table at $R$, and let $\Gamma$ be
a context that is well-formed in the language of $T$.
\begin{enumerate}
\item \emph{The set predicate.}  For every well-formed term $u$ of
  \rga's language, which may have free variables: if
  $\Gamma \hst{T} u\NN$, then $\Gamma \hst{T} \Setz(\Vl{u})$.
\item \emph{Foundation, in rule form}
  (\isn{lvg.tc0\_V\_foundg}).  Under the same hypothesis on $u$,
  \[
    \Gamma \hst{T}\; \ri{\kc U}{u,\, \clp{\cset}{\Vl{u}}}{0 = 1} .
  \]
  The antecedent of this rule-implication is the membership of
  $\Vl{u}$ in $\Vl{u}$.
\item \emph{Foundation, in hypothesis form.}  If $R$ also has the
  accessibility law, then for every number $a$,
  \[
    \Tr^{\bar a}\cdot(\clp{\cset}{\Vl{\bar a}}),\ \Gamma
      \;\hst{T}\; 0 = 1 .
  \]
\item \emph{The set predicate, as one sentence over the level}
  (\isn{lvg.tcs\_set\_all}).
  $\Gamma \hst{T}\; \forall v.\ \Setz(\Vl{v})$.
\end{enumerate}
\end{prop}
\isastmtLoc{tc0-V-laneg+1}
\isastmtLoc{tcs-self-bot+1}

The two printed statements are the general forms of part~1 and of
part~3; the premise \isn{lvg Rv Ltv Dv} says that the comparison term
has the order laws and the body and literal laws, and \isn{tc0\_bot}
is the equation $0 = S\,0$, which is $0 = 1$
(\isn{rga.tc0\_bot\_def}).  Parts~1, 2 and~4 use neither the
accessibility law nor the decidedness law.  In part~4 the quantifier
is the universal quantifier of the host, over the numbers, and the
sentence is part~1 under that quantifier: the rule that introduces
the quantifier asks the body at every well-formed term that an
extended context derives to be a number, and part~1 gives it there.
Part~3 uses the
accessibility law and no comparison between two levels: one level
$a$ occurs in it.  Its hypothesis is the second conjunct of the
membership of $\Vl{\bar a}$ in $\Vl{\bar a}$, the accessibility law
supplies the first conjunct, $\Acc_R(\bar a)$, and rule (E) then
applies the rule-implication of part~2 at $u = \bar a$.  The level
$a$ of part~3 is a number quantified in HOL, and part~2 is a rule
form at a term $u$, which may be a variable; no sentence of the host
quantifies over the level in a statement of foundation.  Foundation
in these two forms is what the paper states in the direction of
non-membership: it states no negation of a membership of level
classes.

\vp{derivations in the unbounded hosts at $\Tlv$ and $\Tlc$}
Both comparison terms of \S\ref{sec:lanecnf} have the laws that the
proposition asks.  At the numeral comparison, parts~1 and~2 are the
facts \isn{rga.tc0\_V\_lane} and \isn{rga.tc0\_V\_found}, which the
development proves separately at the numeral order; it compares the
statements.  At the notation order the development names these
instances, at every context that is well-formed in the language of
$\Tlc$.
\begin{itemize}
\item For every number $b$, the unbounded host at $\Tlc$ derives
  $\Setz$ of the level class at $\bar b$ (\isn{rga.tcs\_set\_cnf}).
  The number $b$ is any number; the instances at $\cdn{\omega}$ and
  at $\cdn{\omega+1}$ are named (\isn{rga.tcs\_set\_om},
  \isn{rga.tcs\_set\_om1}).
\item The unbounded host at $\Tlc$ derives the sentence of part~4
  (\isn{rga.tcs\_set\_all\_cnf}).  Its quantifier has no guard and
  ranges over every number, whether the number is a code or not.
\item From the membership of the level class at $\cdn{\omega}$ in
  that same class, added to the context as a hypothesis, the
  unbounded host at $\Tlc$ derives $0 = 1$
  (\isn{rga.tcs\_found\_om}).  This is part~2 at the numeral of
  $\cdn{\omega}$ followed by rule (E); the hypothesis is the whole
  antecedent, with its accessibility conjunct, and the accessibility
  law is not used.
\end{itemize}
Of $\omega$ these instances use only that $\cdn{\omega}$ is a
number.

Part~1 holds at every level term, so the derivability of $\Setz$
separates no two levels: the host derives $\Setz$ of the level class
at $\bar 0$, at the numeral of a number that is not a code and at the
numeral of $\cdn{\omega}$ alike.  The host does not derive $\Setz$
of every number term, however, as a control shows.  Let $y_2$ be
the code of the pair of $2$ and $0$ (\isn{rga.tc0\_y2\_def}), a term
that is neither $0$ nor a class name, since a class name carries the
tag $1$.  From $\Setz(y_2)$ the unbounded host at $\Tlc$ derives
$0 = 1$ (\isn{rga.tcs\_y2\_not\_set\_cnf}; a derivation in that
host).  \vp{classical} Hence the unbounded host at $\Tlc$ does not
derive $\Setz(y_2)$ from no hypothesis
(\isn{rga.tcs\_y2\_underiv}), by the consistency of that host
(\isn{rga.lcd\_consistent0}).

\vp{derivations in the unbounded host}
Part~3 and \cref{prop:classmem} speak of the truth terms of two
levels at one point.  Let $a$ and $b$ be numbers and let the host
derive $\bar a \mathrel{R} \bar b$ at $\Gamma$.  By
\cref{prop:classmem} at $u = \bar a$ the host derives
$\Tr^{\bar b}\cdot(\clp{\cset}{\Vl{\bar a}})$ at $\Gamma$, and by
part~3 the truth term of the level $a$ at the same point, taken as a
hypothesis, gives $0 = 1$.  The development states the two together
(\isn{lvg.tcs\_down}, with the instances \isn{rga.tcs\_down\_num},
\isn{rga.tcs\_down\_cnf}, \isn{rga.tcs\_down\_fin\_om} and
\isn{rga.tcs\_down\_om\_om1}); the comparison is used for the first
of the two statements and not for the second.
\vp{classical; not a fact of the development}
At $\Tlc$ the hypothesis of part~3 is not derivable from no
hypothesis: by a two-line argument from part~3 at the empty context,
the cut rule of the host and the consistency of the unbounded host
(\isn{rga.lcd\_consistent0}).  A check theory of the development
runs the argument at the levels $\cdn{n}$, without stating a fact.

\pfidea
For part~1, the clause of $\Setz$ for the class name $\Vl{u}$ asks,
for every $y$, a rule-implication of $\kc U$ from the membership of
$y$ in $\Vl{u}$ to $\Setz(y)$.  Rule (I) introduces it once
$\Setz(y)$ is derived from that membership
(\isn{c3x\_tr.tc0\_Set\_intro}).  That membership contains the truth atom
$\Tr^{u}\cdot(\clp{\cset}{y})$, and a derived rule of truth-out for
$\Setz$ at the level term $u$ (\isn{lvg.tc0\_tout\_setg}; a rule for
the code of $\Setz$, not a truth-out at a level for arbitrary codes)
leads from this truth atom to $\Setz(y)$.  Part~2 follows from part~1 by a
theorem about every class name of which the host derives $\Setz$
(\isn{c3x\_tr.tc0\_found}), which is an induction along $\Setz$ by
the fixed-point rule of the host.  Part~3 is described above.
\S\ref{app:lvl-cnf} names the facts used.

\paragraph{Relation to the sentences of \S\ref{sec:open}.}
The proofs of \cref{prop:classmem} and of part~1 of
\cref{prop:classset} use the two sentences of \cref{thm:open} in
their forms at a comparison term (\isn{lvg.lvw\_Sing},
\isn{lvg.lvw\_Soutg}; \S\ref{sec:lanecnf}).

\subsection{Truth antecedents and levels, in user terms}
\label{sec:userterms}

This subsection says what the two devices of the section, a truth
constant and a level slot, offer a user, and what each withholds.

A truth constant $\kc U$ over a finite table has the
antecedent ``the sentence coded by $c$ is true'', for a truth term of
the language of that table.  $\ri{\kc U}{c}{b}$ is then a conditional
with a truth hypothesis, a hypothesis at which \rga has no conditional
proof unless it decides it.  The
user gets the laws of the truth term that \S\ref{sec:conIGA} lists,
as derivable rules, and no single biconditional sentence.  The truth term of a
step speaks about the table below only.  No table of this paper has a
constant whose antecedent is truth for the system's own language;
and at a finite table over a valued package the host does
not derive the consistency sentence of its own checker
(\cref{thm:g2}).

A \emph{level slot} moves that boundary without removing it.  With
guarded self-mention one constant with a level slot defines a whole
family of predicates in which level $u$ refers to all levels below
$u$, so one sentence can quantify over levels and induction along
the levels is done inside the system (\S\ref{sec:four}).  In the
level table of \S\ref{sec:level} the constant is a truth constant,
and ``truth at level $x$'' covers the constant's own
rule-implications at levels below $x$: truth at lower levels, never
truth at all levels at once.  Where a bound list is in force
(\S\ref{sec:bound}), the introduction of a rule-implication further
asks the formulas of the bound list, while elimination stays free.

\section{When the Rule-Implication Adds Nothing: Decided Antecedents}
\label{sec:decided}

The antecedent of the predecessor table, the introduction's example,
is an equation between numbers, and \S\ref{sec:veblen} showed that the
rule-implication yields a new sentence at the Veblen table.  This
section states the difference as a theorem.  What distinguishes the two
tables is whether \iga \emph{decides} the table: \iga decides the
predecessor table and does not decide the Veblen table.  The theorem
is about the host with \iga's own fixed-point grammar; for the host
with the full grammar, \S\ref{sec:rfix} gives a partial answer and
states an open question.  All
statements in this section are classical unless a derivation is
named.

\subsection{Deciding a table}

\begin{defi}[\rga antecedents; deciding a table; restricted host;
\isn{sdt\_tab}, \isn{sdt\_decided}]
\label{def:decides}
A table has \emph{\rga antecedents} when each antecedent
$\ante(\kc k, \vec t\,)$ is a well-formed term of the base language
whenever the slots are.  \iga \emph{decides} such a table when,
uniformly in the context, it derives the antecedents decided at
number slots: for every constant $\kc k$, every context $\Gamma$ and
all slots $\vec t$,
\[
  \Gamma \igad t_i\NN \ \text{ for all } i
  \quad\text{implies}\quad
  \Gamma \igad \ante(\kc k, \vec t\,)\BB .
\]
\iga decides the table \emph{at well-formed contexts} when this holds
for every well-formed context $\Gamma$ of \rga; deciding a table
implies deciding it at well-formed contexts.  The \emph{restricted
host} at a table is the host whose fixed-point rule admits only
bodies of the restricted grammar of \S\ref{sec:gfix}, \iga's
positivity grammar read on the extended language; its motives may
still contain rule-implications.  The paper writes
$\Gamma \hstrb{T}{B} c$ for the restricted host at the bound list $B$
of \S\ref{sec:bound}, and $\Gamma \hstr{T} c$ at the empty bound list.
\end{defi}

The predecessor table, the Veblen table and the truth-constant table
have \rga antecedents, and a table whose antecedents mention table
constants does not.  At the predecessor table the displayed condition
reads: if $\Gamma \igad x\NN$ and $\Gamma \igad y\NN$ then
$\Gamma \igad (S\,y = x)\BB$.  It holds, because \iga derives every
equation between numbers decided; so \iga decides the predecessor
table.  Said of one constant, ``\iga decides the antecedent'' means
the displayed condition for that constant; \S\ref{sec:using} used the
phrase in this sense.  Deciding is thus uniform in contexts and
slots, and its failure says nothing about any single closed
instance of an antecedent.  At a table with \rga antecedents, every judgment of the restricted
host is a judgment of the host.

\subsection{At \iga's grammar the base language gains nothing}

\begin{thm}[Decided antecedents; \isn{rga.sdt\_iga\_eqR},
\isn{rga.sdt\_iga\_eqRW}]
\label{thm:decided}
\vp{classical}
Let $T$ be a table with \rga antecedents that \iga decides at
well-formed contexts.  Then at every bound list
$B$, for every well-formed context $\Gamma$ of \rga and every
well-formed term $c$ of \rga,
\[
  \Gamma \hstrb{T}{B} c \quad\text{if and only if}\quad \Gamma \igad c .
\]
\end{thm}

In words: at a table with \rga antecedents that \iga decides, the
restricted host derives, at well-formed contexts, nothing in the base
language that \iga does not derive.

\pfidea
The proof translates
each table constant into a closed term of \rga under which the
translation of a rule-implication $\ri{\kc k}{\vec t}{b}$ converts
to ``not the antecedent, or the consequent''.  The translation of
rule (E) is then disjunctive syllogism, which \iga derives whether
or not it decides the table.  The translation of rule (I) is the deduction theorem at a
decided hypothesis, and this is where the hypothesis of the theorem
is used: \iga derives it when it decides the antecedent.  The
translation is the identity on \rga's language and maps the
restricted grammar into \iga's, so \iga derives the translation of
every judgment in a proof of the restricted host.
The converse inclusion holds as in \cref{thm:empty}: the restricted host's fixed-point rule includes \iga's (\isn{rga.sdt\_iga\_incl\_tabR}).  \S\ref{app:dec-tr} to \S\ref{app:dec-thm} give the proof, with the translations of rules (I) and (E) as numbered lines (\cref{lem:dec-I,lem:dec-E}).

\medskip
At the predecessor table both hypotheses hold.  So, for $\Gamma$ and
$c$ as in the theorem,
$\Gamma \hstrb{\Tpd}{B} c$ if and only if $\Gamma \igad c$: whatever
the restricted host derives about the base language with the help of
$\ri{\kc{pd}}{x,y}{\cdot}$, \iga derives without it.

Read contrapositively, the theorem locates the effect of the
rule-implication.

\begin{cor}[Two tables that \iga does not decide;
\isn{rga.sdt\_vacc\_table\_not\_decided\_sep},
\isn{rga.sdt\_vacc\_table\_not\_decidedW\_sep},
\isn{rga.sdt\_c3\_table\_not\_decided},
\isn{rga.sdt\_c3\_table\_not\_decidedW}]
\label{cor:notdecided}
\vp{restricted hosts at $\Tv$ and $\Ttr$; classical}
\begin{enumerate}
\item The restricted host at the Veblen table derives $\WF(\ltv)$,
  and the restricted host at the truth-constant table derives
  $\ConIGA$, each from no hypothesis at the empty bound list.
\item \iga derives neither sentence
  (\cref{thm:veblen,thm:conIGA}).
\item Hence \iga decides neither table, and decides neither at
  well-formed contexts.
\end{enumerate}
\end{cor}

Part~1 holds because the derivations of \S\ref{sec:veblen} and
\S\ref{sec:conIGA} never apply the fixed-point rule at a body with a
rule-implication.  So the two tables at which
\S\ref{sec:veblen} and \S\ref{sec:conIGA} obtained a new sentence are
tables that \iga does not decide.  \S\ref{app:dec-notdec} proves the corollary and gives a
second proof of the Veblen half of part~3 that uses no derivation in
a host (\cref{lem:dec-vacc}).

For the Veblen table the relation to bivalence can be stated exactly.

\begin{thm}[The restricted host and bivalence;
\isn{rga.sdt\_T1R\_eq\_giv}, \isn{rga.sdt\_c3R\_itb}]
\label{thm:eqgiv}
\vp{classical}
At well-formed contexts $\Gamma$ and well-formed conclusions $c$ of
\rga, the restricted host at the Veblen table with the empty bound
list has the same judgments as \iga extended by the bivalence rule
for $\Acc_{\ltv}$.  At the truth-constant table, every such judgment
of the restricted host is a judgment of \iga extended by bivalence of
the truth term.
\end{thm}

In the first statement the added bivalence rule is what decides the
antecedent; \iga alone does not decide the table
(\cref{cor:notdecided}).  The second statement is one inclusion, and
its converse is not shown.  The host with the full fixed-point rule
contains the restricted host, so at the Veblen table it derives every
judgment of \iga extended by the bivalence rule, as
\S\ref{sec:veblen} noted; the theorem gives no bound from above on
the judgments of the host with the full rule, at either table.  The
proof is in \S\ref{app:dec-eqgiv}.

\subsection{The full fixed-point rule: a partial answer and an open question}
\label{sec:rfix}

\Cref{thm:decided} is about the restricted host.  The host of
\S\ref{sec:host} has more: its fixed-point rule also applies at
bodies that contain a rule-implication mentioning the recursion
variable, such as the body of $\Wri{\kc{pd}}$.  Does that add
judgments of the base language at a decided table?  The paper has a
partial answer.

The translation of \cref{thm:decided} reads $\ri{\kc k}{\vec t}{b}$
as ``not the antecedent, or the consequent'', and for that it uses
the constant together with all its arguments.  Recall from
\S\ref{sec:rows} that a table constant is a term on its own and that
its full number of arguments is its arity plus one.  A constant that
is passed around with fewer arguments, for instance as the term
substituted for a variable, has no such reading.  Call an occurrence
of a constant \emph{saturated} when it carries at least its full
number of arguments.  The translation can be taken in a form that
reads a constant as ``not the antecedent, or the consequent'' only
where the constant is saturated, and leaves an unsaturated constant
as it stands.  Saturation matters because the fixed-point rule asks
its body in a positive grammar, a condition on the syntax of the
body: the translation therefore produces the disjunction itself and
not a term that converts to it, and such a translation does not
commute with the substitution of an unsaturated constant for a
variable (\S\ref{app:dec-sat}).  A derivation is \emph{saturated} when the condition
holds throughout its proof list, in the places that part~1 of
\cref{thm:saturated} names; saturation is a condition on the whole
list.  The theorem says that at a decided
table saturated derivations derive no new judgment of the base
language, so that
every proof of a new judgment, if there is one, contains an
unsaturated constant.

\begin{thm}[The saturated case; \isn{rga.sds\_iga\_eq},
\isn{rga.sds\_localize}]
\label{thm:saturated}
\vp{classical}
Let $T$ be a table with \rga antecedents that \iga decides at
well-formed contexts, and $B$ any bound list.
\begin{enumerate}
\item Consider the derivations of the host at $T$ and $B$, with the
  full fixed-point rule, in which every occurrence of a table
  constant is saturated, everywhere: in every formula of every
  judgment, contexts included, and in every term that a step of the
  substitution rule substitutes for a variable.  For well-formed
  contexts $\Gamma$ and conclusions $c$ of \rga, these derivations
  derive $\Gamma \vdash c$ exactly when $\Gamma \igad c$.
\item Consequently, if a valid proof list of the host at $T$ and $B$
  contains a judgment $\Gamma \vdash c$, with $\Gamma$ and $c$
  well-formed in \rga, that \iga does not derive, then the list
  contains a table constant with fewer than its full number of
  arguments: in a formula of some judgment (a context member or a
  conclusion), or as the term substituted by a step of the
  substitution rule.
\end{enumerate}
\end{thm}

\pfidea
Part~1 is the translation argument of \cref{thm:decided} with the
translation that reads only saturated constants; part~2 is its
contrapositive.  \S\ref{app:dec-sat} gives the saturated
translation, the case of the full fixed-point rule and the step
from part~1 to part~2 (\cref{lem:dec-sat-split}).

\medskip

Both hypotheses hold at the predecessor table, and at a still smaller
table with one constant of arity one and the antecedent $t = 0$.

The saturated derivations are not confined to the restricted rule.
At the predecessor table, with no bound premises, a saturated
derivation of $\neg(0 = S\,0)$ applies the full fixed-point rule at
the body of $\Wri{\kc{pd}}$, a body outside the restricted grammar,
and one of its steps
eliminates that body's rule-implication.  So part~1 covers
derivations that the restricted host of \cref{thm:decided} does not
have.  The example shows only that the rule applies:
$\neg(0 = S\,0)$ is derivable without it.

\paragraph{The open question.}
Whether the host with the full fixed-point rule, at a table with
\rga antecedents that \iga decides at well-formed contexts, derives a
judgment of the base language at a well-formed context that \iga does
not derive is open; in other words, it is open whether the host at
such a table is conservative over \iga for these judgments.  Part~2
of \cref{thm:saturated} localizes the question: a derivation of such
a judgment would contain a table constant with fewer than its full
number of arguments.  At the Veblen table and the truth-constant
table the question does not arise: \iga decides neither
(\cref{cor:notdecided}), and the host derives a sentence there that
\iga does not derive.

\section{The Interpretation of an Accessibility Calculus}
\label{sec:interp}

The theorems of \S\ref{sec:acc} derive well-foundedness sentences at
named tables.  This section states a theorem of another kind, for one
host: an intuitionistic calculus for finitely many accessibility
definitions, each of which may use the earlier ones, with implication
at every formula, is interpreted in the host at the universal table
$\Tu$ of \S\ref{sec:table}.  \Cref{thm:interp} and \cref{cor:interp}
are results of the paper, checked in HOL.  They compare the host with
a calculus that this section defines, and not with a theory of the
literature; \S\ref{sec:cmp-other} shows the chain, cited and argued,
that leads from \cref{cor:interp} to the classical theories
$\mathrm{ID}_k$.  Appendix~\ref{app:cmp-interp} gives the definitions
in full and sketches the proofs.

\paragraph{Why an interpretation.}
\lab{hol; \iga paper} \iga has an induction rule for fixed points,
and for a valid notation $\alpha$ of the Veblen system it derives the
code of $\alpha$ accessible along $\ltv$ if and only if
$\alpha < \varphi(\omega,0)$~\cite[theorem
\isn{gi\_acc\_iff\_below\_pw}]{iga-paper}.  \lab{cited} The
volume~\cite{buchholz81iterated} says of a theory that it writes
$\mathrm{ID}^i_\nu(W)$ and calls ``an `accessible part' theory'',
the theory of its well-ordering proof, that this theory ``proves
$\mathrm{TI}(\alpha)$ for all
$\alpha < \bar\theta\varepsilon_{\Omega_\nu+1}0$''~\cite[pp.~329--330]{buchholz81iterated},
transfinite induction up to every ordinal below the one named.
\lab{argued} Read as intuitionistic arithmetic with $\nu$ iterated
accessibility definitions (\S\ref{sec:cmp-other}), such a theory has
an induction principle for each of its accessible parts, as \iga has
one for its accessibility atoms.  What
the theory has and \iga lacks is a conditional at accessibility
hypotheses.  A well-ordering proof in such a theory applies induction
along an accessibility predicate at formulas that are implications
with an accessibility atom as hypothesis, like the motive ``for every
accessible $e$, $\mathrm{RC}(c,e)$'' of \S\ref{sec:intro}.  \iga has
conditional proof only at a hypothesis that it derives
decided~\cite{ford-conrga}, and \lab{hol} \iga does not decide the
table whose antecedent is the accessibility atom of the Veblen order
(\cref{cor:notdecided}).  \lab{hol} The theorem of this section says
what the rule-implication supplies at this point.  Every implication
$A \to B$ of the calculus is read as a rule-implication at a constant
of $\Tu$ whose template is the translation of $A$.  The rank of that
constant is one above the highest rank of a constant in the template,
and $0$ when the template has no constant (by the definition
\isn{rga.sig\_kc} of the constant), so an
implication to the left of an implication has a constant of lower
rank than the outer implication has.  And the host derives the
translation of the induction axiom of each accessibility definition
at every formula of the calculus, implications included, by its
fixed-point rule (\isn{rga.sit\_ind\_ax}).

\paragraph{The accessibility calculus.}
The definitions of this paragraph are the development's, in ordinary
notation.  The \emph{source terms} are built from variables, $0$ and
the successor $S$ by function symbols $f(s,t)$, one for each index
$f$ of the development's two-place primitive recursive definitions:
the indices are generated from four initial functions (zero, the
successor of the first argument and the two projections) by
composition and primitive recursion, and each symbol comes with the
defining equations of its index.  These are the \emph{compiled
primitive recursive symbols}: the development compiles each index
$f$ to a closed term of \rga that computes the function.  The
\emph{source formulas} are built from equations $s = t$, falsity
$\bot$ and atoms $P_i(t)$ with predicate symbols $P_0, P_1, \ldots$
by $\wedge$, $\vee$, $\to$, $\forall$ and $\exists$; $\neg A$
abbreviates $A \to \bot$.

A \emph{specification} is a finite list
$S = (A_0, R_0), \ldots, (A_{k-1}, R_{k-1})$ of pairs of source
formulas.  The specification is \emph{well-formed} when, for each
$i < k$, the formula $A_i$ has at most the variable $x$ free, the
formula $R_i$ at most the variables $y$ and $x$, and both mention
only the predicate symbols $P_j$ with $j < i$
(\isn{sit\_spec\_ok}).  The earlier symbols may occur anywhere in
$A_i$ and $R_i$, to the left of implications included, and nothing
asks that the relation $R_i$ be decided.  The pair $(A_i, R_i)$ is
read as an \emph{accessibility definition}: $P_i$ is the accessible
part of the relation $R_i(y,x)$, ``$y$ is a predecessor of $x$'', on
the set $A_i$.  The \emph{language of $S$} has the predicate symbols
$P_0, \ldots, P_{k-1}$.  For $i < k$ and a formula $F$ with a
distinguished variable, the \emph{closure axiom} and the
\emph{induction axiom} of $P_i$ are
\begin{align*}
  \mathrm{Clo}_i \;&\equiv\;
    \forall x.\ \bigl(A_i(x) \wedge
       \forall y.\ (R_i(y,x) \to P_i(y))\bigr) \to P_i(x) ,\\
  \mathrm{Ind}_i(F) \;&\equiv\;
    \Bigl(\forall x.\ \bigl(A_i(x) \wedge
       \forall y.\ (R_i(y,x) \to F(y))\bigr) \to F(x)\Bigr)
    \;\to\; \forall x.\ \bigl(P_i(x) \to F(x)\bigr) .
\end{align*}

The \emph{accessibility calculus} over a well-formed specification
$S$ is a natural deduction calculus with judgments
$D; G \srcd{S} C$, where $D$ is a finite set of declared variables
and $G$ a finite set of hypotheses (\isn{sit\_derives}).  Its rules
are those of intuitionistic predicate logic with equality: the
hypothesis rule, the introduction and elimination rules of $\wedge$,
$\vee$, $\to$, $\forall$ and $\exists$, the elimination of $\bot$,
reflexivity, and the substitution of equals.  Its axioms are the
successor axioms $S\,a = 0 \to \bot$ and $S\,a = S\,b \to a = b$, the
defining equations of every function symbol, and, for every $i < k$,
the axiom $\mathrm{Clo}_i$ and the axiom $\mathrm{Ind}_i(F)$ for
every formula $F$ of the language of $S$, parameters allowed; it has
the rule of number induction for every formula of the language of
$S$.  There is no
rule of excluded middle.  A formula that a rule introduces without
taking it from a premise is a formula of the language of $S$ with
its free variables in $D$.  \lab{hol} Weakening, the substitution of
terms for variables in a derivation, the cut, the symmetry,
transitivity and congruence of equality, the axiom form of number
induction,
$A(0) \to \forall x.\,(A(x) \to A(S\,x)) \to \forall x.\,A(x)$, and
the fixed-point inversion
$\forall x.\ P_i(x) \to A_i(x) \wedge \forall y.\,(R_i(y,x) \to P_i(y))$
are derived (\isn{sit\_derives\_sub}, \isn{sit\_ind\_axiom},
\isn{sit\_fp\_inv}, and the facts listed in
Appendix~\ref{app:cmp-interp}).  \lab{argued} So the calculus is, as a set of
theorems, intuitionistic arithmetic over the compiled primitive
recursive symbols with the closure and induction axioms of the $k$
accessibility definitions.

\paragraph{The translation.}
The translation $\trs{C}$ of a source formula $C$ is a formula of
the extended language of the host at $\Tu$.  Two clauses carry the
translation.  An atom $P_i(t)$ becomes $\WS{i} \cdot \trs{t}$, where
$\WS{i}$ is a fixed point of the host, the translation of the
closure antecedent with the recursion variable $w$ in the place of
$P_i$:
\[
  \WS{i} \;\equiv\; \fix\,\bigl(\lambda w.\,\lambda x.\
    \trs{A_i}(x) \wedge
    \forall y.\ \ri{\kc k_{R_i}}{\vec z}{w \cdot y}\bigr) .
\]
An implication $A \to B$ becomes the rule-implication
$\ri{\kc k_A}{\vec z}{\trs{B}}$, where $\vec z$ lists the free
variables of $A$ and $\kc k_A$ is the constant of $\Tu$ whose code is
the code of the template $\trs{A}$ with the slots $\vec z$, so that
the antecedent of $\kc k_A$ at $\vec z$ is $\trs{A}$.  Everything
else is homomorphic: a source term becomes the term of \rga with the
compiled term of $f$ applied to the translated arguments, an
equation becomes an equation, $\bot$ becomes $0 = S\,0$, and
$\wedge$, $\vee$, $\forall$ and $\exists$ become \rga's conjunction,
disjunction, number quantifier and $\neg\forall\neg$.  The fixed
points are defined by recursion on $i$, since $A_i$ and $R_i$
mention only earlier symbols; the body of $\WS{i}$ lies in the full
positivity grammar of \S\ref{sec:gfix} by its added clause, with $w$
in the consequent of a rule-implication.

\begin{thm}[Interpretation of the accessibility calculus;
\isn{rga.sit\_interp}]
\label{thm:interp}
\vp{the host at $\Tu$; checked in HOL; the conclusion is a derivation
in that host}
Let $S$ be a well-formed specification, $D$ a finite set of
variables, $G$ a finite set of formulas of the language of $S$ with
their free variables in $D$, and $C$ a source formula.  If
$D; G \srcd{S} C$, then
\[
  \{\, x\NN : x \in D \,\} \,\cup\, \{\, \trs{A} : A \in G \,\}
  \;\hst{\Tu}\; \trs{C} .
\]
\end{thm}

The proof is an induction on the derivation
(Appendix~\ref{app:cmp-interp}).  The rules of $\to$ become rules
(I) and (E) of \S\ref{sec:rows} at the constant $\kc k_A$; rule (I)
and the host's universal rules ask that slots and terms be numbers,
which is why the declared variables appear as number hypotheses.  The axiom $\mathrm{Clo}_i$ is the
folding of the fixed point $\WS{i}$.  The axiom $\mathrm{Ind}_i(F)$
is the fixed-point rule of the host at the body of $\WS{i}$ with the
motive $\trs{F}$: \lab{derived} the host at $\Tu$ derives the
translation of $\mathrm{Ind}_i(F)$ for every formula $F$ of the
language of $S$, in every context that is well-formed in the
extended language and derives $z\NN$ for each free variable $z$ of
$F$ other than its distinguished variable (\isn{rga.sit\_ind\_ax}).  The motive may contain implications
at any depth and any of the predicate symbols, $P_i$ included.

\paragraph{Sentences with decided matrices.}
The translation of a formula with an implication mentions constants
of $\Tu$.  For one class of sentences the host also derives a
formula of \rga's own language.  The \emph{reading in \rga} of a
source formula $C$ without predicate symbols, written $\rdg{C}$, is
defined like the translation except at implications: a source term
is read as its term of \rga, falsity as $0 = S\,0$, the quantifiers
as \rga's number quantifier and $\neg\forall\neg$, and an
implication $a \to c$ as the disjunction
$\neg\,\rdg{a} \vee \rdg{c}$.  So the reading of a negation $\neg a$
is the disjunction $\neg\,\rdg{a} \vee 0 = S\,0$, and not the
negation of $\rdg{a}$.

\begin{cor}[Decided matrices; consistency of the calculus;
\isn{rga.sit\_interp\_dar}, \isn{rga.sit\_consistent}]
\label{cor:interp}
\vp{the host at $\Tu$; checked in HOL; the conclusion of part~1 is a
derivation in that host}
Let $S$ be a well-formed specification.
\begin{enumerate}
\item Let $C$ be a source sentence built from equations and $\bot$
  by $\wedge$, $\vee$, $\forall$, $\exists$ and by implications
  between quantifier-free formulas, with no predicate symbol.  If
  $\emptyset; \emptyset \srcd{S} C$, then
  $\emptyset \hst{\Tu} \rdg{C}$, and $\rdg{C}$ is a well-formed
  formula of \rga.
\item The calculus does not derive falsity from no hypothesis:
  $\emptyset; \emptyset \srcd{S} \bot$ fails.
\end{enumerate}
\end{cor}

Part~1 applies \cref{thm:interp} and then passes from the
translation to the reading.  \lab{derived} A quantifier-free source
formula without predicate symbols has a decided reading, and in
every context that is well-formed in the extended language and holds
the number hypotheses of the formula's variables, the host derives
the translation of such a formula exactly when it derives the
reading (\isn{rga.sit\_rgd\_iff}).  A sentence
$\forall x.\,\exists y.\,F(x,y)$ with $F$ quantifier-free and without
predicate symbols, negations and implications in $F$ allowed, belongs
to the class of part~1, and
its reading is
$\forall x.\,\neg\forall y.\,\neg\,\rdg{F}(x,y)$.  Part~2 follows
from \cref{thm:interp} at $\bot$ and the consistency of the host at
$\Tu$ (\cref{thm:sound}, part~3, at the numeral package;
\isn{rga.sgu\_consistent}).

\paragraph{An illustration.}
For the specification with the single pair $A_0(x) \equiv x = x$ and
$R_0(y,x) \equiv x = S\,y$, the predecessor relation, the calculus
derives $\forall x.\,P_0(x)$ by number induction and the closure
axiom, and so, by \cref{thm:interp}, the host at $\Tu$ derives
$\forall x.\ \WS{0} \cdot x$ from no hypothesis
(\isn{sit\_prS\_all}, \isn{rga.sit\_prS\_host}).  The development
also checks a specification of two stages whose second relation
mentions $P_0$, so that $P_0$ occurs to the left of an implication in
the closure and induction axioms of the second stage: with function
symbols $g$ and
$f$, let $M(x) \equiv \forall z.\,(g(x,z) = 0 \to P_0(z))$,
$A_1 \equiv M$ and $R_1(y,x) \equiv M(y) \wedge f(y,x) = 0$.  This
specification is well-formed, and the host derives the translations
of its closure axiom, of its induction axiom at every motive with at
most $x$ free, and of its fixed-point inversion
(\isn{sit\_S2\_ok}, \isn{rga.sit\_S2\_clo\_host},
\isn{rga.sit\_S2\_ind\_host}, \isn{rga.sit\_S2\_inv\_host}).  The second
specification illustrates the shape of the pairs used in the chain of
\S\ref{sec:cmp-chain}; it is not an instance of a theory of the
literature.

\paragraph{What is mechanized, and what is not shown.}
\Cref{thm:interp} and \cref{cor:interp}, the derived rules of the
calculus named above and the two illustrations are theorems of the
development.  So are the facts about the specification whose pairs
have the shape of the accessibility definitions of the
volume~\cite{buchholz81iterated}, which \S\ref{sec:cmp-other} uses in
the chain to the theories $\mathrm{ID}_k$; that chain is cited and
argued, and no link of that chain before \cref{cor:interp} is a
result of the paper.

What the host derives is the translation of a formula or, for the
class of \cref{cor:interp}, the reading in \rga of a sentence, with
\rga's quantifiers, falsity as $0 = S\,0$ and implication between
quantifier-free formulas as a disjunction.  \Cref{thm:interp} is
about the intuitionistic calculus only, and the hosts have no rule of
excluded middle for the formulas of the calculus.  For a sentence
outside the class of \cref{cor:interp}, \cref{thm:interp} gives the
translation, a formula with constants of $\Tu$ and the fixed points
$\WS{i}$.  The section states no non-derivability other than the
consistency of the calculus (\cref{cor:interp}, part~2), and no
converse: it does not say that a sentence whose translation or
reading the host at $\Tu$ derives is derivable in the calculus.  The
statement is at the universal table, which the argument of
\S\ref{sec:cmp-upper} on the upper side does not cover.

\section{Classical Comparison Points}
\label{sec:compare}

\providecommand{\idprv}{\mathrm{Prv}^{\circ}_1}        %
\providecommand{\idvp}[1]{\mathrm{Prv}_{#1}}            %
\providecommand{\idup}{\mathrm{Prv}_{<\omega}}          %
\providecommand{\idwp}{\mathrm{Prv}_{\omega}}          %

This section places the sentences that the hosts derive against the
classical theories of proof theory, sentence by sentence.  Each
comparison names a classical theory that does not prove the classical
reading of a derived sentence: Peano Arithmetic for \iga's
consistency sentence, $\mathrm{ATR}_0$ and $\mathrm{IR}$ for the
Veblen order, $\mathrm{ID}_k$ at the level $k$,
$\mathrm{ID}_{<\omega}$ and $\Pi^1_1\text{-}\mathrm{CA}_0$ for the
sentences over all finite levels, and $\mathrm{ID}_\omega$ and
$(\Pi^1_1\text{-}\mathrm{CA})+\mathrm{BI}$ at the level $\omega$
(\S\ref{sec:cmp-how} introduces these theories).  Each comparison
rests on a theorem checked in HOL together with short steps that are
cited or argued.
\Cref{tab:compare} lists the comparison points,
\S\ref{sec:cmp-rows} discusses them row by row, and the text labels
every statement:
\begin{itemize}
\item \lab{cited}: a theorem of the literature, quoted with its
  source;
\item \lab{hol}: a theorem of this paper's development, checked in
  HOL; the rest of the paper tags such a theorem \textsc{[classical]},
  and this section avoids that word because it speaks about classical
  theories (a statement so labeled is never a fact about a classical
  theory);
\item \lab{derived}: a derivation in the named host;
\item \lab{argued}: a short argument from cited results that is not
  mechanized;
\item \lab{predicted}: an expectation that is not established here; at
  most an unmechanized argument is described.
\end{itemize}
Two numbered statements of the section are theorems of the
development, stated in full because the comparisons lean on them.
\Cref{prop:calib} says what a host derives from a well-foundedness
sentence that it derives.  \Cref{thm:b87} is the bound theorem of
section~4 of~\cite{buchholz87independence}, its Theorem~4.0, for
derivability predicates that the development defines; the step from
these predicates to the classical theories $\mathrm{ID}_v$,
$v \le \omega$, is argued.  The non-inclusions of the table are from one
side: no ordinal is formalized in the development, and bounds from
above on the hosts are predicted only (\S\ref{sec:cmp-upper}).

The main text gives, for each row of the table, the sentence, what
the host derives, the theorems of HOL, the cited theorem and the
argued steps by name.  Appendix~\ref{app:cmp-full} gives the
definitions, the routes and the argued steps in full, and
Appendix~\ref{app:cmp-top} sketches the proofs of the statements
labeled \lab{hol} or \lab{derived}.  The Isabelle facts behind these
statements are listed, subsection by subsection, in the index of
Appendix~\ref{app:stmts}.

\begin{table}[tbp]
\centering
\footnotesize
\setlength{\tabcolsep}{4pt}
\begin{tabular}{@{}>{\raggedright\arraybackslash}p{0.15\linewidth}>{\raggedright\arraybackslash}p{0.15\linewidth}>{\raggedright\arraybackslash}p{0.25\linewidth}>{\raggedright\arraybackslash}p{0.2\linewidth}>{\raggedright\arraybackslash}p{0.17\linewidth}@{}}
\toprule
Sentence and deriving host & Theories that do not prove its classical
reading & Mechanized \lab{hol} & Argued & Cited\\
\midrule
\multicolumn{5}{@{}l}{\emph{Sentences of first-order arithmetic}}\\[0.3ex]
$\mathit{Ter}_k$, $k \ge 1$\newline (host at $\Tu$; at $k = 1$ also
the host at $\Tbh$)
  & $\mathrm{ID}_k$
  & \cref{thm:b87}: the sentence does not satisfy $\idvp{k}$
  & reading of the symbols; containment of $\mathrm{ID}_k$
  & none on this route\\
$\mathit{Ter}_\omega$\newline (host at $\Tq$)
  & $\mathrm{ID}_\omega$, $(\Pi^1_1\text{-}\mathrm{CA})+\mathrm{BI}$
  & \cref{thm:b87}: the sentence does not satisfy $\idwp$
  & reading; containment of $\mathrm{ID}_\omega$
  & conservation~\cite[p.~143]{buchholz87independence}\\
$\mathit{Ter}_{\mathrm U}$\newline (host at $\Tl$)
  & $\mathrm{ID}_{<\omega}$, $\Pi^1_1\text{-}\mathrm{CA}_0$
  & the sentence does not satisfy $\idup$
  & reading, with a choice of symbol; containment
  & conservation~\cite[p.~203]{buchholz86new}\\
$\ConIGA$\newline (host at $\Ttr$)
  & Peano Arithmetic
  & a derivation of $0=1$ in Peano Arithmetic yields one in
    \iga~\cite{iga-paper}
  & that Peano Arithmetic proves this implication; reading of the
    sentence
  & G\"odel's second theorem\\
$\Sn n$, $\Cona a$ & none & \multicolumn{3}{@{}l}{no comparison is made}\\
\midrule
\multicolumn{5}{@{}l}{\emph{Well-foundedness sentences}}\\[0.3ex]
$\WF(\ltv)$\newline (host at $\Tv$)
  & $\mathrm{ATR}_0$, $\mathrm{IR}$
  & bridge to Pohlers' terms
  & from the classical reading to a well-ordering of type
    $\Gamma_0 + 1$
  & \cite[Thm.~IX.5.7]{simpson09subsystems}; the order type, from~\cite{pohlers89proof}\\
$\WF(\ltbh)$\newline (host at $\Tbh$)
  & $\mathrm{ID}_1$
  & an induction sentence along the order satisfies neither
    $\idvp{0}$ nor $\idvp{1}$
  & reading of the induction sentence; containment
  & none on this route\\
$\WF(\ltk k)$, $k \ge 1$\newline (host at $\Tu$; at $k = 1$ also
the host at $\Tbh$)
  & $\mathrm{ID}_k$
  & the descent sentences and an induction sentence do not satisfy
    $\idvp{k}$
  & reading; containment
  & none on this route\\
$\WF(\ltw)$\newline (host at $\Tl$)
  & $\mathrm{ID}_{<\omega}$, $\Pi^1_1\text{-}\mathrm{CA}_0$
  & the same for $\idup$
  & reading; containment; an elementary step
  & conservation~\cite[p.~203]{buchholz86new}\\
$\WF(\ltq)$\newline (host at $\Tq$)
  & $\mathrm{ID}_\omega$, $(\Pi^1_1\text{-}\mathrm{CA})+\mathrm{BI}$
  & the same for $\idwp$
  & reading; containment; an elementary step
  & conservation~\cite[p.~143]{buchholz87independence}\\
\bottomrule
\end{tabular}
\caption{Classical comparison points.  Every row that names a
classical theory is a non-inclusion, and no non-inclusion is a
theorem of the paper: each is argued from the entries of the last
three columns.  The third column names theorems of HOL; where it
speaks of $\idvp{v}$, $\idup$ or $\idwp$, the theorem is about a
derivability predicate of the development (\S\ref{sec:cmp-term}), and
the step from the predicate to the classical theory is the argued
containment, along which only non-derivability passes.  For the rows
of the termination sentences and of $\WF(\ltbh)$, $\WF(\ltk k)$,
$\WF(\ltw)$ and $\WF(\ltq)$, Appendix~\ref{app:cmp-full} has a second
route, which cites Theorem~4.0 or Theorem~3.1 of the sources in the
place of the theorem about the predicate and has more argued steps.}
\label{tab:compare}
\end{table}

\subsection{What is compared, and how}
\label{sec:cmp-how}

\paragraph{The direction of a comparison.}
Every row of \cref{tab:compare} that names a classical theory is a
non-inclusion: a sentence that a
host derives and whose classical reading is, by citation or argument,
not a theorem of that theory.  A row is not a comparison of strength by
interpretation, since no classical theory is interpreted in a host
and no host in a classical theory.  \S\ref{sec:cmp-other} takes the
other direction: it names sentences that a classical theory proves
and a host does not derive, and it shows the cited and argued chain
that leads from theorems of a classical theory to derivations of one
host.

\paragraph{The classical theories.}
$\mathrm{ID}_k$ is the classical theory of $k$ times iterated
inductive definitions over Peano Arithmetic,
$\mathrm{ID}_{<\omega}$ the union of the $\mathrm{ID}_k$, and
$\mathrm{ID}_\omega$ the theory of $\omega$ times iterated
ones~\cite{buchholz81iterated}.  $\mathrm{ATR}_0$,
$\Pi^1_1\text{-}\mathrm{CA}_0$ and $(\Pi^1_1\text{-}\mathrm{CA})+\mathrm{BI}$
are subsystems of second-order arithmetic~\cite{simpson09subsystems},
and $\mathrm{IR}$ is Feferman's system of predicative
analysis~\cite{feferman64systems}; $\mathrm{ATR}_0$ is conservative
over $\mathrm{IR}$ for $\Pi^1_1$
sentences~\cite{feferman05predicativity}.  For
an ordinal $\alpha$ named in Buchholz's notation
system~\cite{buchholz86new}, $\mathrm{PRWO}(\alpha)$ is the statement
that no primitive recursive sequence descends forever in the segment
of that system below $\alpha$; it is a sentence of first-order
arithmetic.

\paragraph{How a comparison is made.}
Two kinds of sentence are compared.  A sentence of first-order
arithmetic, such as a termination sentence or a consistency sentence,
is its own classical reading, up to the coding of its primitive
recursive functions: where the source's language has predicate
symbols for the primitive recursive relations, an equation between
terms of \rga compiled from primitive recursive definitions is read
by the symbol for the relation that the equation computes.  A well-foundedness sentence $\WF(R)$ of
\S\ref{sec:acc} has a \emph{classical reading} that depends on a
convention: the second-order statement that the primitive recursive
relation computed by $R$ is well-founded; for a first-order theory
such as $\mathrm{ID}_k$ it is the scheme of transfinite induction
along that relation for the formulas of the theory's language (in
$\mathrm{ID}_k$ with $k \ge 1$ this scheme also follows from the
statement that every number lies in the accessible part of the
relation given by an inductive definition).  The section therefore
leads with the sentences of arithmetic.  A comparison point for a
sentence is a classical theory that does not prove the classical
reading of the sentence.  The route to a comparison point for a
well-foundedness sentence takes one of two forms.  In the first
form, used for the Veblen order, a cited theorem
says that a theory does not prove well-foundedness for a primitive
recursive well-ordering of some order type; a
bridge theorem relates the development's order to a notation
system of that order type; and an argued step passes from the classical reading of
$\WF(R)$ to the cited statement.  In the second form, used for
$\ltbh$, $\ltk k$, $\ltw$ and $\ltq$, an argued step passes from the classical
reading of $\WF(R)$ to a sentence of arithmetic, and the comparison
is the one for that sentence; no ordinal enters.  (For $\ltbh$ a
second, cited route has the first form, through the arithmetic
consequence $\mathrm{PRWO}$ of well-foundedness;
Appendix~\ref{app:cmp-wf}.)  For both kinds
of sentence, a comparison says of the host only that it derives the
sentence: a theorem of \S\ref{sec:acc} or \S\ref{sec:truth}, or, for
the termination sentences, a derivation stated in
\S\ref{sec:cmp-term}.

\emph{The base theory of the argued steps.}  \lab{argued} The argued
steps are elementary.  The passage from the classical reading of
$\WF(R)$ to $\mathrm{PRWO}$ takes the set of values of a primitive
recursive sequence, which exists by recursive comprehension, and is
available in the weak base theory $\mathrm{RCA}_0$ of second-order
arithmetic~\cite{simpson09subsystems}, as are the steps that speak
about sets, such as adding a top element to a well-ordering.  No argued step uses a host or
the proof-grounded semantics of a host.

\emph{Why the classical reading is the right one, in the direction of
soundness.}  \lab{hol} A sentence that a host over a valued order
package derives is true in the certificate evaluation
(\cref{thm:sound}).  For the Veblen order and the own-terms order
the development states what this truth gives in HOL.  From the derivation of
$\WF(\ltv)$ in the host at $\Tv$ and the soundness of that host, the
relation of the pairs of numbers at which the comparison term $\ltv$
is not false in the omega-model is well-founded.  From the derivation
of accessibility along $\ltq$ in the host at $\Tq$ and the soundness
of that host, the reading of $\ltq$ is a well-founded relation on the
numbers; a second proof, of the same fact about the terms that the numbers code, uses no host.  In these two
cases the classical reading of the derived sentence is a theorem of
HOL.

\emph{Natural notations.}  The derivability of the well-foundedness
of a primitive recursive well-ordering carries no information about
strength unless the ordering is a natural one.  Beklemishev and
Pakhomov recall Kreisel's example of a computable well-ordering of
order type $\omega$ whose induction scheme implies the consistency of
a given theory, and discuss the problem of natural
well-orderings~\cite{beklemishev24automatic,kreisel68survey}.
The bridge theorems of the subsections below are the evidence that the
orders $\ltv$, $\ltbh$, $\ltk k$ and $\ltw$ are the standard notation
systems and not
orderings made for the purpose: each bridge theorem relates an order
of the development to a HOL port of the definition in the cited
source.  No source read for this paper defines the notation system
of $\ltq$, and its comparison uses
the order only as a well-founded primitive recursive relation
(\S\ref{sec:cmp-wfq}).

\emph{What a derived well-foundedness sentence yields inside a
host.}  The classical reading asks what a classical theory would
prove.  The next proposition says what the host itself derives from a
well-foundedness sentence: that no sequence descends forever, and,
given a reduction procedure, a consistency
sentence.

\begin{prop}[No infinite descent, and consistency from a reduction;
\isn{sgf\_host.sgc\_GTI\_of\_WF},
\isn{sgf\_host.sgc\_ConOf\_of\_gentzen}]
\label{prop:calib}
\vp{hosts at every table and bound list; the hypotheses are
derivations in \rga}
Let $T$ be a table, $B$ a bound list and $R$ a closed well-formed
term of \rga.  Below, $\mathit{lt}(a,b)$ abbreviates the equation
$\mathit{lt} \cdot a \cdot b = 0$, and an implication
$a \to b$ inside a sentence of \rga is the disjunction
$\neg a \vee b$.
\begin{enumerate}
\item \emph{No infinite descent.}  Let $F$, $\mathit{od}$ and
  $\mathit{lt}$ be closed well-formed terms of \rga such that \rga
  derives, from no hypothesis, three sentences: $F$ is total,
  $\forall p.\,\forall n.\ (F \cdot p \cdot n)\NN$; $\mathit{od}$ is
  total, $\forall x.\ (\mathit{od} \cdot x)\NN$; and $\mathit{lt}$
  lies inside $R$,
  $\forall y.\,\forall x.\ \neg\,\mathit{lt}(y,x) \vee R \cdot y \cdot x$.
  Then for every context $\Gamma$ that is well-formed in the extended
  language, $\Gamma \hstb{T}{B} \WF(R)$ implies
  \[
    \Gamma \hstb{T}{B} \forall p.\ \neg\,\forall n.\
      \mathit{lt}\bigl(\mathit{od}(F \cdot p \cdot S\,n),\,
                       \mathit{od}(F \cdot p \cdot n)\bigr) ,
  \]
  the sentence that no sequence $n \mapsto F \cdot p \cdot n$
  descends forever along $\mathit{lt}$ under the assignment
  $\mathit{od}$.
\item \emph{Consistency from a reduction.}  Let $\mathit{Chk}$,
  $\mathit{Fr}$ and $\mathit{Af}$ be schemas of terms, read as a
  checker, a test for a fragment of proofs and a scan of conclusions,
  and let $\mathit{bad}$ be a closed term.  Suppose that the three
  schemas commute with substitution, that $\mathit{Chk}$ and
  $\mathit{Fr}$ preserve well-formedness, that in every well-formed
  context \rga derives $\mathit{Chk}(p,c)$ and $\mathit{Fr}(p)$
  decided at terms $p$, $c$ that it derives to be numbers, and that
  \rga derives $\mathit{bad}\NN$ and $\mathit{Af}(\mathit{bad})$ from
  no hypothesis.  Let $r$,
  $\mathit{od}$, $\mathit{lt}$ and $F$ be closed well-formed terms of
  \rga such that \rga derives, from no hypothesis:
  \begin{itemize}
  \item the fragment is safe:
    $\forall p.\ \mathit{Fr}(p) \to \neg\,\mathit{Chk}(p, \mathit{bad})$;
  \item $r$ is total, and $r$ is a reduction:
    $\forall p.\,\forall c.\ (\mathit{Chk}(p,c) \wedge \mathit{Af}(c))
     \to \bigl(\mathit{Fr}(p) \vee (\mathit{Chk}(r \cdot p, c) \wedge
     \mathit{lt}(\mathit{od}(r \cdot p), \mathit{od}(p)))\bigr)$;
  \item $F$ is total and iterates $r$ until the fragment is reached:
    $\forall p.\ F \cdot p \cdot 0 = p$, and
    $\forall p.\,\forall n.\ \neg\,\mathit{Fr}(F \cdot p \cdot n) \to
     F \cdot p \cdot S\,n = r \cdot (F \cdot p \cdot n)$;
  \item $\mathit{od}$ is total, and $\mathit{lt}$ lies inside $R$, as
    in part~1.
  \end{itemize}
  Then $\emptyset \hstb{T}{B} \WF(R)$ implies
  $\emptyset \hstb{T}{B} \forall p.\ \neg\,\mathit{Chk}(p, \mathit{bad})$.
\end{enumerate}
\end{prop}

Part~1 is the precise sense in which a host that derives $\WF(R)$
derives the usual arithmetic consequence of well-foundedness: the
conclusion of part~1 is a sentence of \rga's language that contains
no accessibility atom.  The derivations of the termination sentences
at the finite levels, in \S\ref{sec:cmp-term}, apply part~1 at
$R = \ltk k$.  Part~2 is the conditional of Gentzen-style consistency
proofs: from a reduction procedure whose ordinal assignment descends
inside $R$, a host that derives $\WF(R)$ derives the consistency
sentence of the checker.  Both parts are ports to the hosts of two
lemmas of the \iga development, with the derived well-foundedness
sentence in the place of a bound on the ordinal assignment; the ports
add no ordinal analysis.  The development instantiates part~2 at \rga's own checker, still as a conditional on a reduction, and at no checker of a classical theory.  Appendix~\ref{app:cmp-top} sketches the proofs of \cref{prop:calib} and of the other statements of this section that are labeled \lab{hol} or \lab{derived}.

\subsection{The termination sentences and the bound theorem}
\label{sec:cmp-term}

A family of termination sentences gives the cleanest comparison
points: its members are sentences of first-order arithmetic, and the
comparison rests on a theorem of the source that speaks about every
$\Pi^0_2$ sentence.  The development proves that theorem for
derivability predicates of its own (\cref{thm:b87}).

\paragraph{The cited theorem.}
\lab{cited} Buchholz's terms are built from
$0$ by the symbols $D_v$ with $v \le \omega$ and by finite sums; the
numbers are identified with the terms $0, 1, 1+1, \ldots$, where $1$
is $D_0 0$; and the source defines, for each term $a$ and each $z$
in a set $\mathrm{dom}(a)$, a term $a[z]$ by six
clauses~\cite[pp.~135--136]{buchholz87independence}.  \lab{argued} At
a number $z = n$, $a[n]$ plays the role of the $n$-th member of a
fundamental sequence of $a$.  \lab{cited} The source
defines ``$D^0_v a := D_v a$, $D^{m+1}_v a := D_v D^m_v a$,
$c^m_v := D_0 D^m_v 0$'', so that the term $D_0 D^n_v 0$ has
$n+1$ symbols $D_v$ under its outer $D_0$, and a family of functions on the numbers by
``$H_0(n) := n$, $H_a(n) := H_{a[n]}(n+1)$, if
$a \neq 0$''~\cite[p.~142]{buchholz87independence}.  Its Theorem~4.0
reads: ``If a $\Pi^0_2$-sentence $\forall x\,\exists y\,\varphi(x,y)$
($\varphi \in \Sigma^0_1$) is provable in $\mathrm{ID}_v$
($v \le \omega$), then there exists $p \in \mathbb{N}$ such that
$\forall n \ge p\ \exists k < H_{D_0 D^n_v 0}(1)\
\varphi(n,k)$''~\cite[p.~143]{buchholz87independence}.  The Corollary
that the source draws from it is
``$\mathrm{ID}_v \nvdash \forall n\,\exists k\
(D_0 D^n_v 0)[1][2]\cdots[k] = 0$''; and
$(\Pi^1_1\text{-}\mathrm{CA})+\mathrm{BI}$ does not prove the
corresponding statement about a hydra game with labels up to
$\omega$~\cite[Thm.~III]{buchholz87independence}.

\paragraph{The derived sentences.}
The development has
closed terms $F_k$ (for each level $k$), $F_\omega$ and
$F_{\mathrm U}$ of \rga, compiled from primitive recursive
definitions that follow the source's clauses for $a[z]$ on codes of
terms.  \lab{derived} For each fixed $k \ge 1$ the host at the
universal table derives
\[
  \mathit{Ter}_k \;\equiv\; \forall n.\,\exists j.\ F_k \cdot n \cdot j = 0
\]
(\isn{rga.sgc\_B87\_lit\_univ}), and the host at $\Tbh$ derives the
sentence $\mathit{Ter}_1$ (\cref{prop:bh1}); the host at $\Tq$ derives the
sentence $\mathit{Ter}_\omega$ of the same shape, whose matrix says
that the second component of the pair $F_\omega \cdot n \cdot j$ is
$0$ (\isn{rga.sgcw\_B87W}); and the host at $\Tl$ derives one
\emph{uniform} sentence that quantifies over the level as well,
\[
  \mathit{Ter}_{\mathrm U} \;\equiv\; \forall k.\,\forall n.\,\exists j.\
    F_{\mathrm U} \cdot \langle k, n\rangle \cdot j = 0
\]
(\isn{rga.sgc\_B87\_uni}).  Below, $f_k(n,j)$ and $f_{\mathrm U}(k,n,j)$
are the numbers that the definitions behind $F_k \cdot n \cdot j$
and $F_{\mathrm U} \cdot \langle k,n\rangle \cdot j$ compute, and
$f_\omega(n,j)$ is the second component of the pair that the
definition behind $F_\omega \cdot n \cdot j$ computes.

\paragraph{The bounds.}
\lab{hol} The development ports the clauses of
$a[z]$, the terms $c^n_v$ and the function $H$ of the source to HOL,
as functions on a datatype of terms
(Appendix~\ref{app:cmp-bound}); in this paragraph, the notation of
the source inside a statement labeled \lab{hol} stands for these
ports.  The development's sequences start, as
in~\cite[p.~204]{buchholz86new}, from the term with $n$ symbols
$D_k$ under the outer $D_0$, one fewer than in the term $D_0 D^n_k 0$
of~\cite{buchholz87independence}.  So for all $k$, $n$ and $j$,
\[
  f_k(n+1, j) = 0 \quad\text{exactly when}\quad
  (D_0 D^n_k 0)[1][2]\cdots[j] = 0
\]
(\isn{rga.b87c\_matrix}): the matrix of $\mathit{Ter}_k$ at $n+1$ is
the matrix of the Corollary at $n$, and $\mathit{Ter}_k$ has one more
instance, at $n = 0$, whose sequence starts from the term $D_0 0$.
So $\mathit{Ter}_k$ is not literally the sentence of the Corollary,
and the comparison goes through Theorem~4.0 itself, by the following
bound: for all $k$,
$n$ and $m$,
\[
  f_k(n+1, m) = 0 \quad\text{implies}\quad
  H_{D_0 D^n_k 0}(1) \le m + 1
\]
(\isn{rga.b87c\_bound}).  Let $\varphi_k(n,j)$ be the relation
$\exists m.\ m + 1 = j \wedge f_k(n+1, m) = 0$.  By the bound, no
$j < H_{D_0 D^n_k 0}(1)$ satisfies $\varphi_k(n,j)$, at any $n$; in
particular the statement ``there exists $p$ such that
$\forall n \ge p\ \exists j < H_{D_0 D^n_k 0}(1)\ \varphi_k(n,j)$''
is false (\isn{rga.b87c\_not\_thm40}).  The same three facts hold of
$f_\omega$, with the terms $D_0 D^n_\omega 0$ and the port of $H$ to
the terms with the symbol $D_\omega$ (\isn{rga.b87cw\_matrix},
\isn{rga.b87c\_boundW}, \isn{rga.b87c\_not\_thm40W}), and the bound
and the false statement hold of $f_{\mathrm U}(k, n+1, m)$ at every
$k$ (\isn{rga.b87c\_bound\_uni}, \isn{rga.b87c\_not\_thm40\_uni}).
These theorems are about the values in $\mathbb{N}$ of primitive
recursive functions and about the port of $H$.  They mention no
classical theory, and their statements mention no code of a term.

\paragraph{The derivability predicates.}
\lab{hol} For every natural number $v$ the development defines a
\emph{derivability predicate} $\idvp{v}$ on sentences, and one more,
$\idwp$, at $\omega$.  Each is a predicate of HOL, given by a
calculus and an axiom set; none of them is a first-order theory of
the literature, and none is a system of this paper.  Terms are built
from variables, $0$ and the successor symbol $'$.  Formulas are in
negation normal form over three kinds of atoms: $R(t_1, \ldots, t_n)$,
with a symbol $R$ for every relation on the natural numbers,
primitive recursive or not; $N t$, for an auxiliary predicate of the
source's infinitary system; and $P^{\mathfrak A}_s t$ and
$P^{\mathfrak A}_{<s} t_0 t_1$, for each operator form $\mathfrak A$
and each term $s$, the \emph{stage}.  \lab{argued} The atoms
$P^{\mathfrak A}_s$ are written for the stages of an iterated
inductive definition given by $\mathfrak A$, and
$P^{\mathfrak A}_{<s}$ for the stages before $s$ taken together.
\lab{hol} A \emph{formula of $L_{\mathrm{ID}}$} is a formula with no
atom of $N$ whose atoms of $P^{\mathfrak A}$ and $P^{\mathfrak A}_<$
are at well-formed operator forms (\isn{idv\_LID}).  The calculus is
a Tait calculus with the cut rule (\isn{idv\_pl1}).  The axiom set at
the level $v$ (\isn{idv\_ax}) has six families: every universal
closure of a quantifier-free formula built from relation atoms that
is true in $\mathbb{N}$; induction on the numbers for every formula
of $L_{\mathrm{ID}}$; the closure axioms $(P^{\mathfrak A}.1)$ at
every stage; the induction axioms $(P^{\mathfrak A}.2)$ at the stages
$u < v$, for every formula of $L_{\mathrm{ID}}$; the axioms
$(P^{\mathfrak A}_<)$ that define the earlier stages; and equality
axioms for the argument places of the predicates.  $\idvp{v}(A)$
holds when $A$ is a sentence of $L_{\mathrm{ID}}$ and the calculus
derives $\{A, \neg A_1, \ldots, \neg A_r\}$ for some axioms
$A_1, \ldots, A_r$ of the level $v$ (\isn{idv\_prv}).  The axiom set
at $\omega$ (\isn{idw\_ax}) has, in the place of the fourth family,
$(P^{\mathfrak A}.2)$ with the stage universally quantified, and
$\idwp$ is defined from it in the same way (\isn{idw\_prv}).  The
union $\idup(A)$ holds when $\idvp{v}(A)$ holds for some $v$
(\isn{idu\_prv}); $\idvp{v}(A)$ implies $\idvp{w}(A)$ for $v \le w$
(\isn{idv\_prv\_mono}), and $\idup(A)$ implies $\idwp(A)$
(\isn{idw\_prv\_of\_idu}).  Appendix~\ref{app:cmp-prv} gives the
language, the calculus and the axiom families in full.

\begin{thm}[Theorem~4.0 of Buchholz 1987 for the derivability
predicates; \isn{idv\_thm40}, \isn{idw\_thm40}]
\label{thm:b87}
\vp{classical; about the predicates $\idvp{v}$ and $\idwp$ of the
development, and not about the theories $\mathrm{ID}_v$}
In this statement $H$ and the terms $D_0 D^n_v 0$ are the HOL ports
of the paragraph ``The bounds'', and $f_v$, $f_\omega$ are the
functions of the paragraph ``The derived sentences''.
\begin{enumerate}
\item \emph{The bound.}  Let $v$ be a natural number, and let
  $\varphi(x,y)$ be a formula built from relation atoms and negated
  relation atoms by $\wedge$, $\vee$ and $\exists$.  If
  $\idvp{v}\bigl(\forall x\,\exists y\,\varphi(x,y)\bigr)$, then there
  is a number $p$ such that for every $n \ge p$ some
  $j < H_{D_0 D^n_v 0}(1)$ has $\varphi(n,j)$ true in $\mathbb{N}$.
  If $\idwp\bigl(\forall x\,\exists y\,\varphi(x,y)\bigr)$, then
  there is a number $p$ such that for every $n \ge p$ some
  $j < H_{D_0 D^n_\omega 0}(1)$ has $\varphi(n,j)$ true in
  $\mathbb{N}$.
\item \emph{The termination sentences.}  For a natural number $v$
  let $R_v$ be the symbol for the relation $f_v(n,j) = 0$, and let
  $R_\omega$ be the symbol for the relation $f_\omega(n,j) = 0$.
  Then, for every $v$,
  \[
    \text{neither}\quad
    \idvp{v}\bigl(\forall x\,\exists y\ R_v(x,y)\bigr)
    \quad\text{nor}\quad
    \idvp{v}\bigl(\forall x\,\exists j\,\exists m\,
       (m' = j \wedge R_v(x', m))\bigr)
  \]
  (\isn{idv\_not\_B87}), and
  \[
    \text{neither}\quad
    \idwp\bigl(\forall x\,\exists y\ R_\omega(x,y)\bigr)
    \quad\text{nor}\quad
    \idwp\bigl(\forall x\,\exists j\,\exists m\,
       (m' = j \wedge R_\omega(x', m))\bigr)
  \]
  (\isn{idw\_not\_B87W}).
\end{enumerate}
\end{thm}

Part~1 is Theorem~4.0 of the source with a derivability predicate of
the development in the place of $\mathrm{ID}_v$.  Its proof follows
the source's section~4: an infinitary system with the rules
$\Omega_{u+1}$ for $u < v$, and for every $u$ at $\omega$, cut
elimination, collapsing, the bound theorem, and the embedding of the
calculus and of each axiom.  Appendix~\ref{app:cmp-idv} and
Appendix~\ref{app:cmp-idw} name every lemma and every departure from
the print.  Part~2 follows from part~1 and the bounds.  The second
sentence of each pair is derivable if the first is (\isn{idv\_shift},
\isn{idw\_shift}), by a derivation in the calculus with the axiom
$\forall x\,(x = x)$; and part~1, applied to the second sentence,
contradicts \isn{rga.b87c\_not\_thm40} at $k = v$ and
\isn{rga.b87c\_not\_thm40W}.  The counterparts of part~2 for the
union $\idup$, for the descent sentences and for induction along a
relation are stated in \S\ref{sec:cmp-rows}, at the rows that use
them.

\lab{hol} Three further theorems guard against a vacuous reading.
The atom of the empty relation with no arguments, a false sentence,
satisfies neither $\idvp{v}$ nor $\idwp$
(\isn{idv\_prv\_sent\_ctrl}, \isn{idw\_prv\_sent\_ctrl}).  For no
sentence $A$ do $\idvp{v}(A)$ and $\idvp{v}(\neg A)$ both hold, and
the same is true of $\idwp$ (\isn{idv\_prv\_consistent},
\isn{idw\_prv\_consistent}).  And the sentence
$\forall x\,\exists y\,(x = y)$ satisfies both predicates
(\isn{idv\_prv\_ctrl}, \isn{idw\_prv\_ctrl}), so part~1 has a
hypothesis that is satisfied.

\paragraph{What the theorem does not state.}
\phantomsection\label{sec:cmp-limits}%
\Cref{thm:b87} states nothing about a theory $\mathrm{ID}_v$.  A
theorem about a host and a theorem about a predicate meet at single
sentences: the host derives the sentence, and the predicate does not
hold of the reading of that sentence.  The development states no
general relation between what a host derives and what $\idvp{v}$,
$\idup$ or $\idwp$ holds of.  Part~2 does not state that the
termination sentences are true in $\mathbb{N}$.  \lab{hol} The
development proves their truth separately, about the ported
sequences: every sequence at a finite level reaches $0$
(\isn{b87\_terminates}), and so does every sequence at $\omega$
(\isn{b87w\_terminates}); the values of $f_k$ decode to the members
of these sequences (\isn{rga.pr2fi\_oSeq}), and those of $f_\omega$
to relabeled members (\isn{rga.sgcw\_rd}).

\paragraph{From the theories to the predicates.}
\lab{argued} The predicate $\idvp{v}$ is not the theory
$\mathrm{ID}_v$ of the source, and the step between them is an
argument about the print.  Read each primitive recursive predicate
symbol of the source's language as the symbol of the relation that
it denotes, and write every formula in negation normal form.  In
this reading every axiom of $\mathrm{ID}_v$ has its universal closure
in the axiom set at the level $v$, or satisfies $\idvp{v}$, and a
derivation in predicate logic becomes a derivation of the calculus.
Hence every sentence of $L_{\mathrm{ID}}$ that $\mathrm{ID}_v$ proves
satisfies $\idvp{v}$, in this reading.  In the same way every
sentence of $L_{\mathrm{ID}}$ that $\mathrm{ID}_\omega$ proves
satisfies $\idwp$, and every such sentence that
$\mathrm{ID}_{<\omega}$ proves, by a proof that lies in some
$\mathrm{ID}_m$, satisfies $\idup$.  The converse fails.  The
language has a symbol for every relation, and the axiom sets contain
every true universal closure of a quantifier-free formula over these
symbols, hence every true $\Pi^0_1$ sentence; they are not
recursively enumerable.  The transfer therefore
runs in one direction: a sentence that does not satisfy $\idvp{v}$ is
not a theorem of $\mathrm{ID}_v$, and that a sentence satisfies
$\idvp{v}$ says nothing about $\mathrm{ID}_v$.  This step is called
\emph{the containment} below.  Appendix~\ref{app:cmp-prv} argues it
family by family, with the passages of the source.

\paragraph{The earlier development at level 1.}
The development also contains an earlier and separate mechanization
of the same section at $v = 1$ only, with a stage-free language and a
derivability predicate of its own, for which it proves the
counterparts of the two parts of \cref{thm:b87} at $v = 1$
(\isn{id1\_thm40}, \isn{id1\_not\_B87}).
It adds two things to the general development: a structure that a few
lines describe and in which, by an argument, all its axioms are true;
and an argued passage from $\mathrm{ID}_1$ by a translation that
collapses the stages (Appendix~\ref{app:cmp-id1-arg}).

\subsection{The comparison points, row by row}
\label{sec:cmp-rows}

\paragraph{The termination sentences.}
\lab{derived} The host at $\Tu$ derives $\mathit{Ter}_k$ for each
$k \ge 1$, the host at $\Tbh$ derives $\mathit{Ter}_1$
(\cref{prop:bh1}), the host at $\Tq$ derives $\mathit{Ter}_\omega$, and the
host at $\Tl$ derives $\mathit{Ter}_{\mathrm U}$
(\S\ref{sec:cmp-term}).  \lab{cited} The first-order language $L$ of
the source has ``constants for primitive recursive predicates (among
them the symbol $<$ for the arithmetic `less'
relation)''~\cite[p.~143]{buchholz87independence}.  \lab{argued} The
sentence $\mathit{Ter}_k$ is read as $\forall n\,\exists j\ P_k(n,j)$,
with $P_k$ the symbol for the primitive recursive relation
$f_k(n,j) = 0$; in the reading of the containment this sentence is
$\forall x\,\exists y\ R_k(x,y)$, the first sentence of
\cref{thm:b87}, part~2.  Hence, by that theorem and the containment,
$\mathrm{ID}_k$ does not prove $\mathit{Ter}_k$, for every $k \ge 1$,
and in the same way $\mathrm{ID}_\omega$ does not prove
$\mathit{Ter}_\omega$.  \lab{cited} ``$\mathrm{ID}_\omega$ proves the
same arithmetic sentences as
$(\Pi^1_1\text{-}\mathrm{CA})+\mathrm{BI}$''~\cite[p.~143]{buchholz87independence}.
\lab{argued} So the second theory does not prove
$\mathit{Ter}_\omega$ either.

For the uniform sentence the theorem about the predicates is one for
the union.  \lab{hol} Let $R_{\mathrm U}(x,j)$ be the symbol for the
relation ``the definition behind $F_{\mathrm U} \cdot x \cdot j$
computes $0$'', so that $R_{\mathrm U}(\langle k,n\rangle, j)$ holds
exactly when $f_{\mathrm U}(k,n,j) = 0$, and let
$R'_{\mathrm U}(k,n,j)$ be the ternary symbol for
$f_{\mathrm U}(k,n,j) = 0$.  Then
\[
  \text{neither}\quad
  \idup\bigl(\forall x\,\exists j\ R_{\mathrm U}(x,j)\bigr)
  \quad\text{nor}\quad
  \idup\bigl(\forall k\,\forall n\,\exists j\,\exists m\,
     (m' = j \wedge R'_{\mathrm U}(k,n',m))\bigr)
\]
(\isn{idu\_not\_B87U}).  \lab{argued} With the containment,
$\mathrm{ID}_{<\omega}$ proves neither of the two sentences.  The
language $L$ has no function symbol for pairing, so one argued step
remains for $\mathit{Ter}_{\mathrm U}$, and it depends on the reading:
with the binary symbol the sentence is the first displayed sentence,
and what is argued is that this is a fair reading of a sentence whose
host form pairs $k$ and $n$ by a term; with the ternary symbol the
step from the sentence to the second displayed sentence, inside some
$\mathrm{ID}_m$, is argued.  \lab{cited}
``$\Pi^1_1\text{-}\mathrm{CA}_0$ proves the same arithmetic sentences
as $\bigcup_{v<\omega} \mathrm{ID}_v$''~\cite[p.~203]{buchholz86new}.
\lab{argued} So neither $\mathrm{ID}_{<\omega}$ nor
$\Pi^1_1\text{-}\mathrm{CA}_0$ proves $\mathit{Ter}_{\mathrm U}$.

On this route the reading of the symbols and the containment are
argued, and the conservation results are cited; the route uses
neither a citation of Theorem~4.0 nor the agreement of the ports with
the print.  The second route cites Theorem~4.0 of the source and
argues three steps: the reading, a step of logic inside the theory,
and that the ports transcribe the clauses of the source
(Appendix~\ref{app:cmp-cited}).  Appendix~\ref{app:hydra} gives the
hydra readings of the sentence at $\omega$.

\paragraph{The consistency sentences.}
\phantomsection\label{sec:cmp-con}%
\lab{hol} \iga does not derive $\ConIGA$.  \lab{derived} The host at
the truth-constant table derives it (\cref{thm:conIGA}).  The
sentence is a universal sentence of arithmetic, and its classical
reading says that \iga's checker accepts no proof of $0=1$.
\lab{hol; \iga paper} If Peano Arithmetic derives $0=1$, then \iga
derives $0=1$; the proof of this theorem transforms a derivation and
uses no soundness theorem of \iga~\cite[theorem
\isn{gi\_ConPA\_relative}]{iga-paper}.  \lab{argued} The
transformation is elementary, so Peano Arithmetic proves that the
consistency of \iga implies the consistency of Peano Arithmetic;
with the identification of the classical reading of $\ConIGA$ with
the consistency of \iga, through the faithfulness of \iga's checker,
G\"odel's second incompleteness theorem~\cite{godel31uber} gives that
Peano Arithmetic, if consistent, does not prove the classical reading
of $\ConIGA$.  \lab{argued; \iga paper} On the upper side, the \iga
paper argues that the soundness proof of \iga formalizes in
$\mathrm{ID}_1$, a reading that the \iga paper calls ``classical and
not mechanized as a formalization''~\cite{iga-paper}.  \lab{argued}
Under that reading $\mathrm{ID}_1$ proves the classical reading of
$\ConIGA$, by the standard step from a formalized soundness proof to
consistency.
No classical theory is compared with the sentences $\Sn n$ or with the
sentences $\Cona a$: second incompleteness at the hosts yields no
such comparison, and which classical theories prove these sentences
is not addressed by any source read for this paper.

\paragraph{The sentence $\WF(\ltv)$.}
\phantomsection\label{sec:cmp-wfv}%
\lab{hol} The internal order term reads, on codes of terms, as
the comparison of valid terms of the development's Veblen notation.  Under an explicit translation, which
flattens $\varphi(a,b)+c$ into its list of principal summands, and
its inverse, the valid terms of that notation correspond bijectively
to the terms of Pohlers' set $\mathrm{PC}_{\mathrm{NF}}(0)$ as the
development transcribes its definition, and the comparison on valid
terms is exactly the term comparison given by the three clauses of
Theorem~17.8(2) of~\cite{pohlers89proof} for $\varphi$-terms together
with the lexicographic comparison of additive normal forms (7.10
there).  These are two theorems of the development:
the first reads the internal order term through the least
model, and the second is pure HOL.  \lab{cited} That this
comparison is the order of
the denoted ordinals is Theorem~17.8(2) for $\varphi$-terms and, for
sums, elementary ordinal addition (7.3(iii), 7.4; the text numbers no
statement of it); that the terms of $\mathrm{PC}_{\mathrm{NF}}(0)$
name exactly the ordinals below $\Gamma_0$, each by exactly one term,
is Lemma~17.23 ($\Gamma_0 = \mathrm{PC}(0)$) with the remark that
follows it~\cite[p.~84]{pohlers89proof}.  \lab{cited} The supremum of
the order types of primitive recursive well-orderings that
$\mathrm{ATR}_0$ proves well-ordered is $\Gamma_0$, and the same holds
of $\mathrm{IR}$~\cite[Def.~IX.5.1, Thm.~IX.5.7]{simpson09subsystems};
Simpson attributes the result for $\mathrm{ATR}_0$ to Friedman,
McAloon and Simpson~\cite{friedman82finite} and the result for
$\mathrm{IR}$ to Feferman~\cite{feferman64systems}.
$\Gamma_0$ is also the least ordinal that is not predicatively
provable in the sense of Feferman and
Sch\"utte~\cite{feferman64systems,schutte65predikative,feferman05predicativity}.  \lab{argued} So the
classical reading of $\WF(\ltv)$ implies the well-foundedness of the
primitive recursive linear order that $\ltv$ induces on codes of
valid terms, of order type $\Gamma_0$; a theory
that proved it would prove well-ordered an ordering of type
$\Gamma_0 + 1$, by adding a top element; hence neither
$\mathrm{ATR}_0$ nor $\mathrm{IR}$ proves it.  The cited definition
ranges over all primitive recursive well-orderings, so the argued
step uses no arithmetization of the terms other than the
development's own.

\paragraph{The sentences $\WF(\ltk k)$ and $\WF(\ltbh)$.}
\phantomsection\label{sec:cmp-wfk}%
The comparison for $\WF(\ltk k)$ runs through \cref{thm:b87}, like the
comparison for the termination sentence, and uses no ordinal.
\lab{hol} Let $t_k$ be the primitive recursive test of the order:
$t_k(y,x) = 0$ exactly when the pair $(y,x)$ lies in the relation
that the term $\ltk k$ computes, the relation of its true pairs in
the least omega-model (\isn{rga.pr2fi\_sgcLtIdx}), and let $T_k$ be
the relation symbol of $t_k(y,x) = 0$.  Along the sequences of
\S\ref{sec:cmp-term}, the test fails at two consecutive members
exactly when the sequence has reached $0$: for all $k$, $n$ and $j$,
$t_k\bigl(f_k(n, j+1), f_k(n, j)\bigr) \neq 0$ exactly when
$f_k(n,j) = 0$ (\isn{rga.b87c\_nodesc\_iff}).  Three notations state
the theorems.  For a binary relation symbol $R$ and a formula $F(x)$,
\[
  \mathrm{TI}(R, F) \;\equiv\;
  \exists x\,\bigl(\forall y\,(\neg R(y,x) \vee F(y)) \wedge
     \neg F(x)\bigr) \;\vee\; \forall x\,F(x)
\]
is the instance at $F$ of induction along $R$, in negation normal
form.  For a primitive recursive binary function $s$, the symbol
$N^{R,s}(n,j)$ stands for the relation ``$R(s(n,j+1), s(n,j))$
fails'', read as ``the sequence $s(n,\cdot)$ does not descend at
$j$''.  And
\[
  F^{R,s}_0(x) \;\equiv\; \forall n\,\forall j\,\bigl(s(n,j) \neq x
     \vee \exists i\ N^{R,s}(n,i)\bigr),
\]
where $s(n,j) \neq x$ is the negated atom of the graph of $s$, says
that every sequence $s(n, \cdot)$ that passes through $x$ fails to
descend at some index.  For every relation symbol $R$, every such $s$
and every level $v$, $\idvp{v}\bigl(\mathrm{TI}(R, F^{R,s}_0)\bigr)$
implies $\idvp{v}\bigl(\forall n\,\exists j\ N^{R,s}(n,j)\bigr)$
(\isn{idv\_W}), by a derivation in the calculus that $F^{R,s}_0$ is
progressive.  Write $N_k$ for $N^{T_k,f_k}$.  Then, for every $k$,
\[
  \text{neither}\quad
  \idvp{k}\bigl(\forall n\,\exists j\ N_k(n,j)\bigr)
  \quad\text{nor}\quad
  \idvp{k}\bigl(\forall n\,\exists j\,\exists m\,
     (m' = j \wedge N_k(n', m))\bigr)
\]
(\isn{idv\_not\_desc}; these two are the \emph{descent sentences} at
$k$), by part~1 of \cref{thm:b87} against a bound for the indices of
non-descent (\isn{rga.b87c\_bound\_desc}); and
\[
  \text{not}\quad \idvp{k}\bigl(\mathrm{TI}(T_k, F^{T_k,f_k}_0)\bigr)
\]
(\isn{idv\_not\_TI\_lv}).  The formula $F^{R,s}_0$ has no atom of the
auxiliary predicate $N$ and no atom $P^{\mathfrak A}$.  It is built from two relation
atoms and has the form
$\forall\,\forall\,(\text{negated atom} \vee \exists\,\text{atom})$;
where $R$ is the symbol of a primitive recursive test, as $T_k$ is
here and as the symbols of the tests of $\ltw$ and $\ltq$ are below,
both relations are primitive recursive.  The formula is then a
$\Pi^0_2$ formula of arithmetic, and the induction sentence is a
sentence of arithmetic.

\lab{argued} With the containment, $\mathrm{ID}_k$ proves neither the
descent sentences nor the induction sentence.  A theory that proves
the relation $t_k(y,x) = 0$ well-founded, in the form of induction
along it for the formulas of its language, proves the induction
sentence, which is the instance at one formula of arithmetic.  Hence
$\mathrm{ID}_k$ does not prove the classical reading of
$\WF(\ltk k)$, the sentence that the host at $\Tu$ derives
(\cref{thm:four}, part~2) and that, at $k = 1$, the host at $\Tbh$
derives as well (\cref{prop:bh1}).  What is argued on this route is that the
induction sentence is an instance of the classical reading of
well-foundedness, the reading of the symbols, and the containment.
The non-inclusion does not use the place of $\ltk k$ among the
notation systems of the literature.  \lab{hol} The order is the
pullback, along the coding, of the segment of Buchholz's system below
$D_0 D_{k+1} 0$, and \lab{cited} $\mathrm{ID}_k$ does not prove
$\mathrm{PRWO}(\psi_0\varepsilon_{\Omega_k+1})$~\cite[Thm.~3.1]{buchholz86new}.
Appendix~\ref{app:cmp-wf} gives these statements with their sources,
and the cited route through Theorem~4.0.

For $\WF(\ltbh)$ the theorem about the predicates is at the levels
$0$ and $1$.  \lab{hol} Let $T_{\mathrm{BH}}$ be the symbol for the
relation that the term $\ltbh$ computes (\isn{idv\_Lbh\_rel}), and
$s_{\mathrm{BH}}$ the sequence $f_1$ with every member replaced by
the code of the same term in canonical form.  The induction sentence
along $T_{\mathrm{BH}}$ yields the termination sentence of level~$1$
at every level (\isn{idv\_TIbh\_B87}).  Since $\idvp{1}$ does not
hold of that termination sentence (\cref{thm:b87}, part~2), and since
derivability passes upward in the level,
\[
  \text{for } v \le 1:\quad \text{not}\quad
  \idvp{v}\bigl(\mathrm{TI}(T_{\mathrm{BH}},
     F^{T_{\mathrm{BH}},s_{\mathrm{BH}}}_0)\bigr)
\]
(\isn{idv\_not\_TIbh1}).  \lab{argued} With the containment at
$v = 1$, $\mathrm{ID}_1$ does not prove this instance of induction
along the relation of $\ltbh$, and so not the classical reading of
$\WF(\ltbh)$, the sentence that the host at $\Tbh$ derives
(\cref{thm:four}, part~1).  This route uses the relation that the
term $\ltbh$ computes as it is.  A second route, through the cited
Theorem~3.1 of~\cite{buchholz86new} at $k = 1$, identifies the
development's coding with the source's by argument
(Appendix~\ref{app:cmp-wf}).

\paragraph{The sentence $\WF(\ltw)$.}
\phantomsection\label{sec:cmp-wfw}%
The comparison follows that for $\ltk k$, with the uniform sequence
in the place of the sequences at one level and the union $\idup$ in
the place of $\idvp{k}$.  \lab{hol} Let $T_{\mathrm U}$ be the
relation symbol of the primitive recursive test of the order $\ltw$
(\isn{rga.pr2fi\_sgcLtUIdx}), $s_{\mathrm U}(x,j)$ the number that the
definition behind $F_{\mathrm U} \cdot x \cdot j$ computes, and
$N_{\mathrm U}$ the relation $N^{T_{\mathrm U}, s_{\mathrm U}}$.
Then
\[
  \text{neither}\quad
  \idup\bigl(\forall x\,\exists j\ N_{\mathrm U}(x,j)\bigr)
  \quad\text{nor}\quad
  \idup\bigl(\forall k\,\forall n\,\exists j\,\exists m\,
     (m' = j \wedge N_{\mathrm U}(\langle k,n'\rangle, m))\bigr),
\]
the second with a ternary relation symbol for its matrix
(\isn{idu\_not\_descU}), and
\[
  \text{not}\quad
  \idup\bigl(\mathrm{TI}(T_{\mathrm U},
      F^{T_{\mathrm U},s_{\mathrm U}}_0)\bigr)
\]
(\isn{idu\_not\_TI\_U}).  \lab{argued} With the containment,
$\mathrm{ID}_{<\omega}$ proves neither the descent sentences nor the
induction sentence, and so not the classical reading of $\WF(\ltw)$,
the sentence that the host at $\Tl$ derives (\cref{thm:four},
part~3).  For $\Pi^1_1\text{-}\mathrm{CA}_0$, the classical reading
implies the descent sentence, a sentence of arithmetic, by the
elementary step described in the block ``The base theory of the
argued steps'' of \S\ref{sec:cmp-how}, and \lab{cited}
$\Pi^1_1\text{-}\mathrm{CA}_0$ and $\mathrm{ID}_{<\omega}$ prove the
same sentences of arithmetic~\cite[p.~203]{buchholz86new}.
\lab{argued} Hence $\Pi^1_1\text{-}\mathrm{CA}_0$ does not prove the
classical reading either.  As for $\ltk k$, the non-inclusion does
not use the place of the order in the literature: \lab{hol} $\ltw$ is
the pullback of Buchholz's segment below the term $D_0 D_\omega 0$,
\lab{cited} which has order type
$\psi_0\Omega_\omega$~\cite[Lemma~2.3(b)]{buchholz86new}
(Appendix~\ref{app:cmp-wf}).

\paragraph{The sentence $\WF(\ltq)$.}
\phantomsection\label{sec:cmp-wfq}%
No source read for this paper defines a notation system whose levels
are indexed by its own countable terms.  No order type of $\ltq$ is
proved, and the comparison uses none; one bound from below is argued
after the comparison.  \lab{derived} The host at
$\Tq$ derives $\mathit{Ter}_\omega$ (\isn{rga.sgcw\_B87W}), and
\lab{hol} at every table and bound list, a host that derives
accessibility of every number along $\ltq$ from no hypothesis
derives $\mathit{Ter}_\omega$
(\isn{sgf\_host.sgcw\_lit\_of\_accT}).  For the classical reading of
$\WF(\ltq)$ the comparison runs as for $\ltk k$.  \lab{hol} In this
paragraph $\ltq$ stands also for the relation symbol of the primitive
recursive test of the order (\isn{idw\_Rq}); the relation of this
symbol is the reading of the comparison of the own-terms package
(\isn{idw\_Rq\_sgq}).  Let $s_q(n,j)$ be the \emph{measured value} of
the pair that the definition behind $F_\omega \cdot n \cdot j$
computes: the number that the assignment of the host's no-descent
sentence gives to the pair (\isn{idw\_Sq}, \isn{idw\_Sq\_val}).  The
test fails between the measured values of two consecutive members
exactly when the sequence has reached $0$: for all $n$ and $j$,
$N^{\ltq,s_q}(n,j)$ exactly when $f_\omega(n,j) = 0$
(\isn{rga.b87cw\_nodesc\_iff}, \isn{idw\_ND\_q\_iff}).  Then
\[
  \text{neither}\quad
  \idwp\bigl(\forall n\,\exists j\ N^{\ltq,s_q}(n,j)\bigr)
  \quad\text{nor}\quad
  \idwp\bigl(\forall n\,\exists j\,\exists m\,
     (m' = j \wedge N^{\ltq,s_q}(n', m))\bigr)
\]
(\isn{idw\_not\_descW}), and
\[
  \text{not}\quad
  \idwp\bigl(\mathrm{TI}(\ltq, F^{\ltq,s_q}_0)\bigr)
\]
(\isn{idw\_not\_TI\_q}); the implication from the induction sentence
to the descent sentence holds for $\idwp$ at every relation symbol
and every primitive recursive sequence (\isn{idw\_thmW}).  The three
sentences do not satisfy $\idup$ either
(\isn{idw\_not\_descW\_idu}, \isn{idw\_not\_TI\_q\_idu}).
\lab{argued} With the reading of the induction sentence as an
instance of $\WF(\ltq)$ and the containment, $\mathrm{ID}_\omega$
proves neither the descent sentences nor the induction sentence, and
so not the classical reading of $\WF(\ltq)$.  \lab{cited} The step to
$(\Pi^1_1\text{-}\mathrm{CA})+\mathrm{BI}$ is the cited conservation
result~\cite[p.~143]{buchholz87independence}, \lab{argued} with the
elementary step described in the block ``The base theory of the
argued steps'' of \S\ref{sec:cmp-how}.  Appendix~\ref{app:cmp-wf}
gives the reading of the test through the development's port of
Buchholz's terms with the label $\omega$, and the cited route.

For the order type of the own-terms order the paper argues one
statement, a bound from below.  \lab{hol} The port of the notation
system of~\cite{buchholz86new}, with the levels $0, 1, 2, \ldots$
and $\omega$, is mapped into the own-terms system by an injective
map under which, at all terms, one term is below another in the port
exactly when its image is below the other's image; and the map sends
every valid term whose top summands all have level~$0$ to a valid
countable term of the own-terms system (\isn{bwe\_emb}; a term of the
port is a list, possibly empty, of principal terms $D_u a$, its
\emph{top summands}, and $u$ is the level of $D_u a$).  The images of
these terms are closed downward: a valid countable own-terms term
below the image of such a term is itself the image of such a term
(\isn{bwe\_down}), so the copy is an initial part of the own-terms
order on its valid countable terms.  In the port, the valid terms
whose top summands all have level~$0$ are exactly the valid terms
below $D_1 0$ (\isn{bwe\_top0\_seg}).
\lab{argued} The port is the system $(\mathrm{OT}, <)$ of the source,
by the clause-by-clause match that the development records with the
port, the identification that the rows of $\ltbh$, $\ltk k$ and
$\ltw$ use for their places in the literature; under it the valid
terms of the port below $D_1 0$ are the source's set
$\{x \in \mathrm{OT} : x < D_1 0\}$.  \lab{cited} That set has order
type
$\psi_0\varepsilon_{\Omega_\omega+1}$~\cite[Lemma~2.3(c)]{buchholz86new}.
\lab{hol} On its valid countable terms the own-terms order is linear
and well-founded (\isn{otq\_wf\_cnt} for the second).  \lab{argued}
Hence its order type on these terms is at least
$\psi_0\varepsilon_{\Omega_\omega+1}$.  The bound is about the
notation order; it assigns nothing to a host and is used by no
theorem, and nothing is argued from above
(Appendix~\ref{app:cmp-wf} gives the steps in full, with the form of
the embedding on codes).

\subsection{The upper side}
\label{sec:cmp-upper}

\lab{predicted} The paper has no upper-bound theorem.  An unmechanized
argument, with five mechanized parts listed in
Appendix~\ref{app:omitted}, suggests that the soundness proof of
\cref{thm:sound} for a finite table without self-mention over the
numeral package, with ranks $0, \ldots, k-1$, can be carried out in
$\mathrm{ID}_{k+1}$.  The argument thus points to $\mathrm{ID}_2$
for the one-rank tables $\Tv$ and $\Tbh$, and to
$\mathrm{ID}_{k+1}$ for a finite table for $\ltk k$.  \lab{hol} The
development has such a table for every $k \ge 1$, with $2k$
constants, and \lab{derived} the host at it derives $\WF(\ltk k)$
and $\mathit{Ter}_k$, as the host at $\Tu$ does
(\isn{rga.sgk\_WF\_otk}, \isn{rga.sgk\_B87\_lit}).
\lab{predicted} The argument
does not cover the tables with self-mention,
with a level slot, the universal table, or the own-terms table, and
the literature read for this paper supports the facts it uses about
the classical theories, not its sharpness.

The comparisons of this section and this argument name different
theories.  For the host at the Veblen table, \S\ref{sec:cmp-wfv}
argues that $\mathrm{ATR}_0$ and $\mathrm{IR}$ do not prove the
classical reading of a sentence that the host derives, and the
argument above points to $\mathrm{ID}_2$ for the soundness proof of
that host; for the host at a finite table for $\ltk k$ the theories
are $\mathrm{ID}_k$ (\S\ref{sec:cmp-wfk}) and $\mathrm{ID}_{k+1}$.
Neither statement is claimed to be sharp: the paper does not say that
a stronger theory fails to prove the sentence, or that a weaker one
suffices for the soundness proof.
\lab{predicted} The method that an upper bound would most plausibly
use is that of Buchholz's
$\Omega$-rule~\cite[Ch.~IV]{buchholz81omega}, a rule for implications
whose antecedent is an inductively defined atom; \S\ref{sec:related}
states the relation of the value clause~\eqref{eq:clause} to that
rule.  No such analysis is attempted here.

\subsection{The other direction}
\label{sec:cmp-other}

\paragraph{Sentences that a classical theory proves.}
The converse non-inclusion holds for every classical theory.
\lab{hol} At every table with primitive recursive coders over a
valued order package, the host derives neither $\Hlt x$ nor $\neg \Hlt x$
for some sentence $\Hlt x$ of the halting family (\cref{prop:re}), and
therefore, by the disjunction property (\cref{cor:props}), not the
disjunction $\Hlt x \vee \neg \Hlt x$; a classical theory proves that
instance of excluded middle.

\paragraph{From theorems of $\mathrm{ID}_k$ to derivations of a host.}
\phantomsection\label{sec:cmp-chain}%
For one host, a chain of cited and argued links leads from theorems
of a classical theory to derivations of the host.  Its last link is
\cref{cor:interp} of \S\ref{sec:interp}, a theorem of the
development; no other link is a theorem of the paper.  Fix
$k \ge 1$.  The source of the first three links is the
volume~\cite{buchholz81iterated}, whose Chapter~V is Buchholz's and
whose Chapter~VI is Pohlers'; $\alpha_k$ is the ordinal that the
volume writes $\bar\theta\varepsilon_{\Omega_k+1}0$.  Each of the first three arrows, from $A$ to $B$, says that every
sentence $\forall x\,\exists y\,F(x,y)$ with $F$ quantifier-free
that $A$ proves is a theorem of $B$, for the third arrow with its
symbols written by the compiled symbols of \S\ref{sec:interp}; the
last arrow says that the host derives the reading in \rga of such a
sentence.
\[
\begin{array}{@{}l@{\qquad}>{\raggedright\arraybackslash}p{0.6\linewidth}@{}}
\mathrm{ID}_k & \\[0.3ex]
\quad\big\downarrow
  & \lab{cited}: conservative for $\Pi^0_2$
    sentences~\cite[Ch.~VI, Thm.~5.5]{buchholz81iterated}\\[0.3ex]
\mathrm{HA}_{<\alpha_k} & \\[0.3ex]
\quad\big\downarrow
  & \lab{argued}, from a quoted
    passage~\cite[pp.~329--330]{buchholz81iterated}:
    $\mathrm{ID}^i_k(W)$ proves $\mathrm{TI}(\beta)$ for each
    $\beta < \alpha_k$\\[0.3ex]
\mathrm{ID}^i_k(W) & \\[0.3ex]
\quad\big\downarrow
  & \lab{argued}: a containment in six parts; the pairs of the
    specification are \lab{hol}\\[0.3ex]
\text{the accessibility calculus at $k$ pairs} & \\[0.3ex]
\quad\big\downarrow
  & \lab{hol}: \cref{cor:interp}, part~1\\[0.3ex]
\text{the host at $\Tu$} &
\end{array}
\]
\lab{cited} The first link is Theorem~5.5 of Chapter~VI:
``$\mathrm{ID}_\nu$ is conservative over
$\mathrm{HA}_{<\bar\theta\varepsilon_{\Omega_\nu+1}0}$ with respect
to $\Pi^0_2$-sentences''~\cite[p.~332]{buchholz81iterated}; its
proof takes the sentences in the form $\forall x\,\exists y\,F(x,y)$
``with a quantifierfree formula $F$''.  \lab{argued} The second link
reads $\mathrm{HA}_{<\alpha_k}$ as intuitionistic arithmetic with
transfinite induction below $\alpha_k$ as a scheme, and takes from
the volume's remark on the theory $\mathrm{ID}^i_\nu(W)$ of its
well-ordering proof that this theory proves each of the finitely
many instances that a proof uses; the volume does not state the
containment as a numbered result.  \lab{argued} The third link reads
$\mathrm{ID}^i_k(W)$, whose axioms the volume does not list, as
intuitionistic arithmetic with the two principles of Chapter~V for
the accessible parts $W_u$, and writes these principles as the
closure and induction axioms of a specification with one pair for
each stage $u < k$, in which the relation of a stage mentions the
predicates of the earlier stages to the left of an implication.
\lab{hol} For any three relation symbols in the places of the
volume's three relations, these $k$ pairs form a well-formed
specification at every $k$, and the calculus has their closure and
induction axioms and derives their fixed-point inversion
(\isn{rga.cv5\_specp\_ok}, \isn{rga.cv5p\_W1}, \isn{rga.cv5p\_W2\_x},
\isn{rga.cv5p\_W\_inv}); the development also transcribes the
notation system of Chapter~V and defines compiled symbols that
compute the three relations in HOL (\isn{rga.cv5\_Sd\_read},
\isn{rga.cv5\_Kd\_read}, \isn{rga.cv5\_Ld\_read}).  \lab{argued} Not
shown is that the calculus derives the properties of these symbols
that the well-ordering proof of Chapter~V uses, so the containment
stays argued.  Appendix~\ref{app:cmp-chain} gives the quotations and
the six parts in full.

\lab{argued} Hence, by the cited Theorem~5.5, the two containments
and \cref{cor:interp}: for every finite $k \ge 1$ and every sentence
$\forall x\,\exists y\,F(x,y)$ with $F$ quantifier-free that
$\mathrm{ID}_k$ proves, the host at the universal table derives,
from no hypothesis, the reading in \rga of that sentence with the
terms of $F$ written by the compiled symbols.  In short, and under
the argued links, the host at $\Tu$ derives the readings in \rga of
the $\Pi^0_2$ theorems of $\mathrm{ID}_k$, for each finite $k$.
What the host derives is the reading of \S\ref{sec:interp}, with
\rga's quantifiers, falsity as $0 = S\,0$ and implication between
quantifier-free formulas as a disjunction; it is not the sentence of
the classical theory.  The passage from $\mathrm{ID}_k$ to an
intuitionistic system is the cited Theorem~5.5, which speaks about
$\Pi^0_2$ sentences only.  The chain has no converse: nothing here
says that a sentence derived by the host at $\Tu$ is a theorem of
some $\mathrm{ID}_k$.

\section{Related Work}
\label{sec:related}

\paragraph{The base systems.}
\rga~\cite{rga-paper} is the base, with its internal reasoning and
the exact deduction theorem in~\cite{ford-conrga} and G\"odel's
theorems for it and its extensions in~\cite{goedel-paper}.
\iga~\cite{iga-paper} adds fixed-point induction; its paper derives
the first four well-foundedness sentences of \S\ref{sec:acc}
(all but the one for the own-terms order) from bivalence rules and,
for $\ltw$, from an adopted claim, and \iga's consistency sentence
from bivalence of the truth term.  It prices those additions
semantically: bivalence of
accessibility at the Veblen order and at the orders of Buchholz's
notation at finite levels keeps the system proof-grounded, the
adopted claim for all finite levels is shown omega-sound and
consistent, and \iga with bivalence of the truth term is sound for a
closed-off model and not sound for the omega-model.
The present paper obtains these sentences from one formula former and
a table, in proof-grounded systems.  The term ``proof-grounded'' is
defined in the \iga paper and in the paper on
coinduction~\cite{iga-paper,coind-paper}; Definition~\ref{def:pg} is
the form used here for the hosts, which adds decidability of proofs.
Omega Grounded
Arithmetic~\cite{oga-paper} extends \rga in the other direction, by
a decidedness rule for universals that is sound for the omega-model
and is not admissible in the host at the consolidated table
(\S\ref{sec:pg}).

\paragraph{The slash.}
The certificate evaluation of \S\ref{sec:eval} has the shape of the
slash of Kleene and
Aczel~\cite{kleene62disjunction,aczel68saturated}, which Troelstra
presents with its variants~\cite[Ch.~III, \S 1, Definition~3.1.2 and
Theorem~3.1.4]{troelstra73metamathematical}.  The clauses of the
evaluation for the universal quantifier and for the rule-implication
ask, besides truth, a derivation in the system itself.  The
disjunction and witness properties of \cref{cor:props} are the
classical applications of a slash, and in a slash with derivability
conjuncts, as in the evaluation, the half ``true implies derivable''
is built in while soundness is the content.  The evaluation is not a
slash clause for clause.  Kleene's clause for the universal
quantifier, in Troelstra's presentation, has no derivability
conjunct, while the evaluation has one; Aczel's variant of the
slash has one too, in the higher-order form that Lambek and Scott
give~\cite[Theorem~2.2, p.~497, and p.~499]{lambek83new}.  A slash
has no side for falsity, while the evaluation
assigns the value false as well as the value true; and the clause for
the rule-implication differs from the clause of a slash for the
conditional in the three respects that \S\ref{sec:eval} lists.  A
slash is a recursion on the logical complexity of formulas, over a
fixed theory.  A formalized slash that uses the provability predicate
of the system itself, made definable by a stratification by logical
complexity, is old as well: Troelstra presents one, after
Kreisel~\cite[Ch.~III, \S 1]{troelstra73metamathematical}.
To the author's knowledge, a slash-style evaluation, one whose
clauses ask both a derivation in the system itself and truth, had not
been given for a type-free system with self-reference before the
papers of this series, in which the evaluation of \iga has such a
clause for the universal quantifier~\cite{iga-paper}
(\S\ref{sec:bg}); the present paper adds the clause for the
rule-implication.  Here
the evaluation is not defined by recursion on formulas: it is an
inductive definition whose parameter the level evaluation fixes
beforehand, and the guard and
accessibility conditions on a table, over a valued order package, are
what make the system sound for it.  Myhill's levels of implication, as Flagg and Myhill and
Cantini give them~\cite{flagg87implication,cantini93extending}, are the closest precedent outside this series for the clause of the
rule-implication: in them the truth of a
type-free conditional is a deducibility at a lower level, but an
infinitary one over a model, and the preservation of truth is not a
conjunct of the clause: Flagg and Myhill's clause has none, and
Cantini asks it as a condition on the deducibility relation;
the paragraph on levels of implication below says more.

\paragraph{Conditionals in theories of truth and paradox.}
Curry's paradox~\cite{curry42inconsistency} is the reason grounded
systems restrict conditional proof.
The first control of \S\ref{sec:controls} is that paradox at a table
that fails the guard condition, and the fourth is that paradox at a
table that meets every condition, in the rules with the slot premises
removed.  The paracomplete theories of truth
after Kripke~\cite{kripke75outline} face the same limit.  Field adds
a new conditional to a paracomplete truth
theory~\cite{field08saving}; Aczel and Feferman add a biconditional
that keeps truth and comprehension schemes
consistent~\cite{aczel80curry,feferman84toward}; Fitch's basic logic
avoids the paradoxes by omitting negation, and has no
conditional~\cite[p.~114]{fitch42basic}.  The rule-implication differs from
these in two respects.  Its antecedents are fixed by a table, so that
the conditional is not a connective of the whole language; and its
semantics asks a proof of the system itself as a certificate
(\S\ref{sec:eval}; \cref{cor:props}, part~3).
Rules (I) and (E) have the form of the two rules of a validity
predicate, which introduce ``$B$ follows from $A$'' from a derivation
of $B$ from $A$ and eliminate it by detachment, and the first control
is Curry's paradox in the form that it takes for such a predicate;
Beall and Murzi write of two flavors of Curry's
paradox~\cite{beall13two}, and Nicolai and Rossi study principles
for a consequence relation that is expressed in the object
language~\cite{nicolai18principles}.  The rule-implication keeps both
rules in full, rule (I) with its slot premises, and gives up the
generality of the antecedent: the antecedents come from a table.  Of
the answers to the paradox, the hierarchical one of Myhill's levels
is the nearest to this, and the next paragraph takes it up.  Among
the axiomatic theories of truth, the system PKF of Halbach and
Horsten is also given by rules and not in classical logic: it is a
sequent calculus for Strong Kleene logic that lacks the classical
rules which move a formula across the sequent arrow under a
negation~\cite[\S\S 4 and~5, pp.~690--693]{halbach06axiomatizing}, so
that conditional proof is not available in general;
Halbach and Nicolai study what this restriction of the logic
costs~\cite{halbach18costs}.  On the side of combinatory logic, the systems of
illative combinatory logic block Curry's paradox by a restriction on
the introduction of implication: in the system for propositional
logic of Barendregt, Bunder and Dekkers, the rule that introduces
$X \supset Y$ from a derivation of $Y$ from $X$ has the further
premise that $X$ is a
proposition~\cite[Table~6, p.~774, and Example~2.4, p.~775]{barendregt93systems},
as \rga and \iga pass from a hypothetical derivation to an
implication written as a disjunction only at an antecedent that they
derive to be decided (\S\ref{sec:bg}); rule~(I) of the hosts, for the
rule-implication, has no premise of this kind.  In Aczel's Frege
structures~\cite{aczel80frege}, as Dybjer presents
them~\cite[\S 5, p.~537]{dybjer00general}, a type-free implication
$a \supset b$ is a proposition when $a$ is a proposition and $b$ is a
proposition provided that $a$ is true, and truth occurs negatively in
the schema for implication, which Aczel treats by an operator that is
monotone for an ordering of conservative extension; the value clause
of the rule-implication meets the same negative occurrence and treats
it by the level evaluation (\S\ref{sec:eval}).  The second control of
\S\ref{sec:controls} is in the style of Yablo's
paradox~\cite{yablo93paradox}: an order that is not well-founded
plays the part of Yablo's infinite sequence of sentences, and the
derivation is finite.

\paragraph{Levels of implication.}
An implication whose truth is a derivability is not new in type-free
systems.  The idea goes back to Myhill's levels of
implication~\cite{myhill75levels,myhill84paradoxes}.
As Flagg and Myhill present the levels and prove them
consistent~\cite{flagg87implication}, they are a
sequence of implications over a type-free logic with comprehension
and with excluded middle for propositions only: an implication of level $n$ is true when
its consequent is derivable from its antecedent at the level below,
in an infinitary system over a model, and false when its antecedent
is true and its consequent false; the levels block Curry's paradox.
Cantini, after Myhill's levels, studies implications whose truth is
an abstract deducibility relation that is required to preserve truth,
and whose deducibility relation admits infinite sets of
premises~\cite[\S 7]{cantini93extending}.
The ranks and level slots of Definition~\ref{def:table} are a level
discipline of this general kind, with differences.  Here a rank
restricts what the antecedent of a constant mentions, and the hypothetical derivation
and the consequent are unrestricted; a rule-implication is never
false; and truth of a rule-implication asks a finite proof of the
system itself, together with the preservation of truth.

\paragraph{Definitions and stratification.}
An implication that expresses ``from $A$, $B$ is derivable'' also
occurs in the logics of definitions.  The definitional reflection of
Halln\"as and
Schroeder-Heister~\cite{hallnas91partial,schroeder-heister93rules}
treats atoms defined by clauses, definitions that are not
well-founded included.  McDowell and Miller, settling a conjecture that they attribute to
Schroeder-Heister, prove cut elimination, and with it consistency, for a
logic with definitions and induction under such a condition: every
predicate symbol has a level, and an atom to the left of an
implication in the body of a clause has a level strictly below the
level of the head~\cite{mcdowell00cut}.  The guard condition is a
stratification in this sense (\S\ref{sec:tables}).  Its level slot
has a closer relative.  Tiu's ground
stratification~\cite{tiu12stratification,guermond25ground} assigns
levels to the ground instances of atoms, as the level slot does.  Tiu
shows it consistent for definitions read as fixed points, and
Guermond and Nadathur extend this to a logic that also has inductive
definitions, provided that each inductively defined predicate is
stratified by its name alone; they show by a short counterexample
that ground stratification of an inductively defined predicate can
make the logic inconsistent~\cite{guermond25ground}.  Their
counterexample has the inductive clause ``odd of a successor $s\,X$
is defined as: odd $X$ implies falsity'' and an auxiliary predicate
``even'', defined as a fixed point.  The induction rule for ``odd'',
applied with ``even'' and with its negation as invariants, derives
falsity from ``odd $t$'' for every $t$; so ``odd $0$ implies
falsity'' is derivable, hence ``odd of $s\,0$'', and falsity follows
from that~\cite[\S 3]{guermond25ground}.

The hosts combine a stratification of instances with fixed-point
induction, so the question why the counterexample does not apply is a
fair one.  The general answer is \cref{thm:sound}: the hosts are
sound, and so do not derive $0=1$, at every table over a valued order
package.  The particular answer is \cref{prop:indrule}.  \lab{hol}
The parity table of \S\ref{sec:tables} transcribes the inductive
clause as table data, with a guard literal added, so that
$\ri{\kc c}{t}{0=1}$ stands for ``$t$ is odd''; the auxiliary
predicate is not transcribed.  The table meets every table condition
and its hosts do not derive $0=1$.  \lab{derived} They derive the
counterparts of ``odd $0$ gives falsity'' and of ``odd $1$''.
\lab{hol} They do not derive $0=1$ from the counterpart of
``odd $1$'', which the derivation of the counterexample obtains by
the induction rule (\isn{rga.sgst\_not\_from\_F1\_gfix},
\isn{rga.sgst\_not\_from\_F1\_noX}); and a transcription of that
induction rule, added to the hosts, derives $0=1$ and is not
admissible in them.  \lab{argued} In two lines: negative
self-reference lives at table constants, which have rules (I) and (E)
and no induction rule, as a definition read as a fixed point has
unfolding and case analysis over its clauses, the reading under which
ground stratification is
consistent~\cite{tiu12stratification,guermond25ground}; and induction
lives at the fixed-point rule, which applies only to fixed-point
terms whose bodies are positive in the recursion variable
(\S\ref{sec:gfix}), which the clause is not.  Whatever the encoding,
a host at a table over a valued order package does not derive a
sentence from no hypothesis together with $0=1$ from that sentence
(part~3 of \cref{thm:sound}, with a cut), so it does not derive both
halves of their contradiction.  Nothing is shown about the logic of
the counterexample, and whether a rule of this shape is admissible at the variant of the
parity table with the self-mention under a negation is open
(\S\ref{sec:indrule}).

\paragraph{Inductive definitions and notation systems.}
The fixed-point rule is Park's induction~\cite{park69fixpoint} and
the induction schema of the theories of iterated inductive
definitions~\cite{feferman70formal,buchholz81iterated}.  Those
theories, whose provable well-orderings are the subject of a paper of
Buchholz and Pohlers~\cite{buchholz78provable}, and the subsystems of
second-order arithmetic~\cite{simpson09subsystems}, are measured in
the literature by notation systems: the Veblen hierarchy up to
$\Gamma_0$~\cite{feferman64systems,schutte65predikative,pohlers89proof}
and Buchholz's
$\psi$-functions~\cite{buchholz86new,buchholz87independence}.  The
present paper uses these notation systems as sources of
well-foundedness sentences and of termination sentences;
\S\ref{sec:compare} lists the classical comparison points that the
cited results give by argument, each step labeled, and proves the
bound theorem of~\cite{buchholz87independence} for derivability
predicates of the development (\cref{thm:b87}).  The value clause~\eqref{eq:clause} has a counterpart in
Buchholz's $\Omega$-rule~\cite[Ch.~IV, p.~192]{buchholz81omega}, which
concludes $P n \to C$, for an inductively defined predicate $P$, from
a family of deductions of $C$ indexed by the normal deductions of
$P n$; the deduction at an index may use the open assumptions of that
index, which the rule discharges; Akiyoshi and Mints extend the rule
so that cut elimination is complete for a subsystem of
$\Pi^1_1$-comprehension~\cite[p.~593]{akiyoshi16extension}.  A host proof of the consequent from the antecedent yields
such a family uniformly, by composition.  Unlike the $\Omega$-rule,
the value clause is a clause of the host's proof-grounded semantics and not an inference rule
of an infinitary calculus, and the clause also asks the preservation
of truth.

\paragraph{Truth, consistency, and sequences of consistency statements.}
The consistency derivations of \S\ref{sec:truth} follow the pattern
by which a compositional truth theory proves the reflection principle
of its base theory, and the family of \S\ref{sec:family} resembles
the hierarchy of iterated truth
theories~\cite{feferman91reflecting}; \S\ref{sec:conIGA} and
\S\ref{sec:family} state the two comparisons, the first with a
reflection sentence for \iga in terms of \iga's truth term that the
host at $\Ttr$ derives (\cref{prop:rfn}).
Halbach's book is a textbook account of axiomatic theories of
truth~\cite{halbach11axiomatic}.
Turing's ordinal logics~\cite{turing39ordinals} and Feferman's
transfinite progressions~\cite{feferman62transfinite} iterate the
addition of consistency or reflection statements along notations,
and the reflection calculi of Beklemishev~\cite{beklemishev05reflection}
analyze such iterations algebraically.  The family of
\S\ref{sec:family} and the bounded hosts of \S\ref{sec:level} share
one feature with such progressions: each system derives a consistency
sentence of the one before.  Along the notation order of
\S\ref{sec:lanecnf} the host at a bound $b$ derives the named
sentence of every $a$ below $b$, for instance of every $\cdn n$ at
$b = \cdn\omega$.  The steps differ from those of a progression: they
add no consistency or reflection axiom, and no theorem of the paper
compares the families with these progressions.  In the family they add truth constants as
hypotheses of a conditional, and at the level table the table is
fixed and the bound on rule (I) changes; the consistency sentence is derived by
an induction on truth.  Closest in the series is the \iga paper's family of
systems with bivalence rules for iterated truth terms, each of which
derives the consistency sentence of the one below and not its own
\cite[theorem \isn{cf\_tower\_strict}]{iga-paper}, modeled on Kripke's
closing-off and comparable to Kahle's universes over Frege
structures~\cite{kahle03universes}.  How the families of the present
paper relate to that family is an open question of
\S\ref{sec:concl}.

\paragraph{Programming-languages and proof-assistant analogues.}
Several devices of this paper have relatives in type theory and
programming languages; the analogies are taken up
where the devices are introduced, and their limits are stated there
or below.  Accessibility in rule-implication form is
the accessibility predicate of type
theory~\cite{nordstrom88terminating}, and the second alternative of
the accessibility condition, an antecedent that carries the conjunct
``my level is accessible'', corresponds to the method of Bove and
Capretta, in which a function takes a proof of its domain predicate
as an argument~\cite{bove05modelling} (\S\ref{sec:intro},
\S\ref{sec:tables}).  The added grammar clause is a condition of
strict positivity~\cite{coquand90inductively} (\S\ref{sec:gfix}).
The level slot is an index of the kind that sized
types~\cite{hughes96proving} and step-indexed
models~\cite{appel01indexed} use, and that guarded
recursion~\cite{nakano00modality} hides behind a modality (\S\ref{sec:tables}).
\lab{argued} The level evaluation of \S\ref{sec:eval} is the same
device on the side of the semantics, the reference to oneself at a
smaller index of an indexed model~\cite{appel01indexed}, applied to a
definition of truth whose self-reference is negative: truth at a pair
of a rank and a level consults the truth of antecedent instances at
smaller pairs only.  A table whose truth term reads the codes of the
antecedents of its own constants, as the level table of
\S\ref{sec:level} does, recalls a universe defined by
induction-recursion, where a set of codes is generated inductively
while the function that decodes them is defined by recursion on the
codes~\cite[p.~525]{dybjer00general}.  This is an analogy with a
limit: the codes here are the numbers of a coding fixed beforehand,
tied to the antecedents by a diagonal construction; the development
uses no inductive-recursive definition; and a host has no universe of
types.  The
disjunction and witness properties are canonicity
(\cref{cor:props}).  The analogies share one limit: a host has no
type system, and its discipline restricts the antecedents of one
conditional.

\paragraph{Mechanized metamathematics.}
\S\ref{sec:goedel} names the mechanized incompleteness theorems that
\cref{thm:g2} joins~\cite{shankar94metamathematics,oconnor05essential,paulson15mechanised,popescu19formally,popescu21distilling}.
Proof assistants have also verified systems of their own kind:
Harrison's work toward the self-verification of HOL
Light~\cite{harrison06towards}, the self-formalization of
higher-order logic~\cite{kumar16self}, and the reflective Milawa
prover~\cite{davis15reflective}.  The families of
\S\ref{sec:truth} have a comparable shape, each host deriving a
consistency sentence of the host one step down.  The object differs:
here the systems are not of the proof assistant's kind; they are
deeply embedded systems with their own certificate semantics.

\paragraph{Mechanized ordinal notations and ordinal analysis.}
Notation systems for ordinals have been mechanized in several proof
assistants.  The Coq library Hydras \&~Co.\ has the ordinals below
$\varepsilon_0$ in Cantor normal form with their well-foundedness,
hydra battles, and a development of $\Gamma_0$ in Veblen normal form
that its documentation describes as a
draft~\cite{casteran22hydra}.  Grimm's development in Coq has three
types of ordinal notations, the largest with the ordering of
Ackermann, of order type beyond $\Gamma_0$, and a proof that this
ordering is a well-ordering~\cite{grimm13three}.
In Isabelle/HOL, hereditary multisets represent the ordinals below
$\varepsilon_0$ syntactically~\cite{blanchette17nested}.  In cubical
Agda, three notation systems for the ordinals below $\varepsilon_0$
are proved equivalent, each with transfinite
induction~\cite{forsberg20three}, and a later framework in homotopy
type theory compares Cantor normal forms, Brouwer trees and
extensional well-founded orders~\cite{kraus23type}.  In HOL4, the
ordinal numbers and their arithmetic are mechanized up to and beyond
$\omega_1$~\cite{norrish13ordinals}.  Two developments in Coq
mechanize consistency proofs of Peano Arithmetic in the style of
Gentzen, with ordinal assignments below $\varepsilon_0$: a thesis
whose abstract describes its implementation as
incomplete~\cite{sinclaire19formally}, and a preprint of
2026~\cite{bryce26draft}.  A recent development in Lean mechanizes
the incompleteness theorems together with provability
logic~\cite{saitou26mechanizing}.
Three software repositories without accompanying papers go further,
in parts dated 2026.  Dockins's Rocq library of constructive ordinals
has notation systems up to the Bachmann--Howard ordinal, based on
Bachmann's hierarchy and well-founded through a denotation into a
type of well-founded trees, and a bound by Hardy functions below
$\varepsilon_0$ on the witnesses of the $\Pi^0_2$ theorems of Peano
Arithmetic~\cite{dockins26ordinals}.  A Lean development by K.~T.~Wu
states, for theories of iterated inductive definitions with one
accessibility operator per level, at the levels $1$, $n$, below
$\omega$ and $\omega$, that transfinite induction along a
$\vartheta$-notation is derivable below a given term and not at it,
by the method of local predicativity~\cite{wu26ordinal}.  A
development by koteitan in Isabelle/HOL and Lean proves well-founded
the part of Buchholz's notation system with finite indices, on the
way to the termination of the pair sequence
system~\cite{koteitan26pss}.  These descriptions rest on a reading of
the theorem statements and definitions in the sources.  None of the
three states a bound on the witnesses of $\Pi^0_2$ theorems of a
theory of iterated inductive definitions, which is the kind of
Theorem~\ref{thm:b87}, and the author knows of no other mechanization
of Buchholz's $\Omega$-rule.

\section{Conclusion and Open Questions}
\label{sec:concl}

The paper set out to say what a strict rule-implication over a table
gives over \iga, within proof-grounded systems.  The answer has three
parts.  The host keeps \iga's semantic properties: it is sound and
complete for a certificate evaluation, and consistent, at every table
over a valued order package (soundness and consistency also at every bound list),
with three controls, one per hypothesis, at which
that hypothesis alone fails and the two rules derive $0=1$, and a
fourth of another kind for the slot premise.  A fifth control adds
a rule: at the parity table, which transcribes the inductive clause
of the counterexample to ground stratification of an inductively
defined predicate, an
induction rule for the table constant makes the extended hosts derive
$0=1$ and is not admissible in the hosts (\cref{prop:indrule}).  A
sixth control removes the condition on slots from the grammar of the
fixed-point rule, and the host with that rule derives $0=1$ at a
table whose host is sound (\cref{prop:slotgram}).  At named
tables with antecedents that serve accessibility in a notation order
or truth of a coded sentence, the host derives
sentences that \iga does not: five well-foundedness sentences,
\iga's consistency sentence and a reflection sentence for \iga
(\cref{prop:rfn}); and in a family of tables and along the
bounds of the level table, each host derives a named consistency
sentence that the host one step down does not; with the bounds of
that construction taken along the order of Cantor normal form codes,
the host at a bound $b$ derives the named sentence of $a$ exactly
when $a$ is below $b$ in the notation order; and at the level tables
the unbounded hosts derive memberships of lower level classes in
higher ones, as single derivations and as one sentence over the lower
level, and derive $0=1$ from the membership of a level class in
itself (\S\ref{sec:classes}).  And at tables with
\rga antecedents that \iga decides,
the restricted host derives, at well-formed contexts, nothing new in
the base language.

What the answer buys can be said in three sentences.  Four
well-foundedness sentences and \iga's consistency sentence, which the
\iga paper obtains from one bivalence rule per predicate, or
from an adopted claim, each addition with a soundness proof of its
own and one at the price of proof-groundedness, come here from one formula former and one table discipline, the
conditions of a table over a valued order package, with one soundness
theorem for all such tables.  The systems that derive
those sentences are sound and complete for their certificate
evaluation, and at tables with primitive recursive coders they are
proof-grounded, with decidable proof checking.  And the theorem on decided
antecedents, with its corollary, is consistent with the gain lying
where \iga does not decide: the two tables at which the paper first
obtains a new sentence (\S\ref{sec:veblen}, \S\ref{sec:conIGA}) are
tables that \iga does not decide.

Against classical theories, the paper places the derived sentences
from one side: \S\ref{sec:compare} gives, by machine-checked theorems, among
them a bound theorem (\cref{thm:b87}, about derivability predicates
of the development), and cited and argued steps, classical theories up to
$\mathrm{ID}_\omega$ and $(\Pi^1_1\text{-}\mathrm{CA})+\mathrm{BI}$
that do not prove them.  Two gaps stand out: a bound from above on
any host at a nonempty table, and comparisons between two nonempty
tables beyond named sentences and inclusions of judgments.  The questions
that the paper leaves are these.

\paragraph{Open questions.}
\begin{enumerate}
\item \emph{The full fixed-point rule at decided tables}
  (\S\ref{sec:rfix}).  Does the host, at a table with \rga
  antecedents that \iga decides at well-formed contexts, derive a
  judgment of the base language at a well-formed context that \iga
  does not derive?
  \Cref{thm:saturated} localizes the question to derivations that
  contain a table constant with fewer than its full number of
  arguments.
\item \emph{A truth constant for the whole system.}  The truth terms
  of \S\ref{sec:family} are generated for any finite list of
  constants.  The paper has no table with a constant whose antecedent
  is truth for a language that contains that constant, except through
  a level slot, where truth at a level reads the rule-implications of
  the table's constants at lower levels only.  Whether a
  table discipline admits more, short of deriving the system's own
  consistency sentence, is open.
\item \emph{The union table.}  The union of the tables $\Tn n$ is a
  table over the numeral package at whose host every $\Sn n$ is
  derived, one derivation per $n$ (\S\ref{sec:family}).  Open is a
  consistency sentence of the host at the union: a primitive
  recursive coding of the union's antecedent function is not built,
  so the union table is not shown to be among the tables at which
  second incompleteness is stated (item~5).  Whether
  the host at the union derives a sentence that says ``$\Sn n$ for
  every $n$'' is open as well.
\item \emph{A consistency sentence for every level.}  At the level
  tables the paper builds one checker and one consistency sentence for
  each bound (\S\ref{sec:bounds}, \S\ref{sec:lanecnf}).  Neither a
  checker that is parametric in the level nor a consistency sentence
  ``for every level'' is built.
\item \emph{Checkers at infinitely many constants.}  Second
  incompleteness is stated at every table with primitive recursive
  coders over a valued order package, for every choice of indices
  that satisfies the interface of the checker, and such indices exist
  at each of these tables (\S\ref{sec:goedel}); the universal table
  and the consolidated tables are instances (\S\ref{sec:table}).  At
  a table with infinitely many constants the indices are given by an
  existential.  Open are indices written out at the universal table
  and the consolidated tables, as they are at a finite list of
  constants, and with them one printed consistency sentence for each
  of these hosts.
\item \emph{An upper bound.}  The argument of
  \S\ref{sec:cmp-upper}, labeled a prediction there, is unmechanized
  and covers only finite tables without self-mention over the numeral
  package.  It does not cover the universal table $\Tu$, which has
  infinitely many constants, or the tables $\Tl$ and $\Tq$, in which
  a constant mentions itself (and $\Tq$ is not over the numeral
  package).  In which classical theory can the soundness proof of
  \cref{thm:sound} be carried out for the host at $\Tu$, at $\Tl$ and
  at $\Tq$?  The question is open at each of the three tables, and
  the paper makes no prediction.
\item \emph{The converse of the interpretation.}  \Cref{cor:interp}
  passes from the accessibility calculus to the host at $\Tu$, for a
  class of sentences.  Let $C$ be a sentence of that class whose
  reading in \rga the host at $\Tu$ derives from no hypothesis.  Is
  $C$ derivable in the accessibility calculus at some well-formed
  specification?  The paper states no converse
  (\S\ref{sec:interp}).
\item \emph{The families.}  No embedding is shown between the hosts
  at $\Tn n$ and the bounded hosts at $\Tlv$ or at $\Tlc$, or between
  the bounded hosts at $\Tlv$ and those at $\Tlc$, and how the hosts
  at $\Tn n$ relate to the \iga paper's systems with bivalence rules
  for iterated truth terms is not addressed.
\item \emph{Induction over a table constant.}  The induction rule of
  \cref{prop:indrule} is not admissible in the hosts at the parity
  table, whose antecedent mentions its constant
  positively.  An antecedent may also mention
  its constant under a negation, and such data can be a table.
  Whether an induction rule of that shape is admissible in the hosts
  at such a table is open; no rule of that shape is shown sound or
  admissible at any table (\S\ref{sec:indrule}).
\end{enumerate}

\section*{Artifact and AI-Assistance Disclosure}
\addcontentsline{toc}{section}{Artifact and AI-Assistance Disclosure}
\label{sec:artifact}

The Isabelle/HOL development is recorded at the tag \artifacttag of
the project repository.
The development was produced by the author directing Claude models
from Anthropic, which mechanized the host and its certificate
evaluation, the soundness, completeness and consistency theorems,
the tables and derivations of \S\ref{sec:acc} and
\S\ref{sec:truth}, the checkers and
second incompleteness at the hosts, the family and the level table,
the theorems on decided antecedents, the controls, the consolidated
table, the user kit, the ports of the cited notation systems, the
mechanization of section~4 of Buchholz's 1987 paper at every finite level and at $\omega$, with an earlier one at level~1, and the build-time checks, and which wrote the first drafts of this paper's
text, with the author reviewing the definitions and the theorem
statements.
  The works on which the statements of \S\ref{sec:interp} and
\S\ref{sec:compare} rest (Buchholz's two papers, the 1981 volume on
iterated inductive definitions, Pohlers' book, Simpson's book and
Feferman's survey of predicativity) were read at their sources by
a model under the author's direction, and the statements quoted from
the first four were checked against page images of those sources.
The other works cited in the paper were in part read at the places
cited and in part cited from bibliographic records or through a
secondary account; the working notes in the paper's directory of the
repository record which, work by work.  Every Isabelle statement printed in this paper is generated
from the theory sources by a document-only session
(\isn{SIGA\_Paper\_Statements}), which proves and defines nothing;
Appendix~\ref{app:mech} names the sessions and the generators, states
the trust base and describes the checks.
The theorem names that this paper gives are those of the development
at the tag, and the build command is
\texttt{isabelle build -d hol SIGA\_Paper\_Statements} together with
the sessions listed in Appendix~\ref{app:mech}: the statement
session loads only a few of their check theories (among them
\isn{RK\_Check3} of \isn{RGA\_SRI}), and the checks run when the
sessions themselves are built.  The script
\texttt{doc/siga/tools/measure.py}, run with \texttt{-{}-sessions},
prints the names of all these sessions on one line for that command.
A build of this list into an empty heap directory, on the sources of
this version, finished without a failure; the build times of its
sessions sum to about six hours, and to about thirty hours of
processor time, on an Apple M4 Max with 36\,GB of memory and ten
threads.
The development is checked with Isabelle2025-2.  Defects of the
inference kernel of that version, in its resolution and unification
code, were reported on the Isabelle users' mailing list in October
2026 (K.~Kappelmann and F.~Huch, ``Soundness-critical issues in
thm.ML'', 27~October 2026); they allow a derivation of a contradiction
by inferences built for the purpose, they reproduce on
Isabelle2025-2, and to the author's knowledge no official release
repairs them at the time of writing.  The triggers described in the
reports are a rule that carries unresolved flex-flex constraints
together with a clash of variable names, and goals with schematic
variables; the development states no schematic goal, and no check
establishes that the first trigger is absent from its proofs.

\bibliographystyle{plainurl}
\bibliography{logic}

\clearpage
\appendix
\sloppy

\section{The Mechanization}
\label{app:mech}

Every theorem of \S\ref{sec:ri}--\S\ref{sec:interp}, \cref{prop:calib},
\cref{thm:b87}, and every
statement labeled \textsc{[hol]} or \textsc{[derived]}, in whatever
section it stands, is a theorem of Isabelle/HOL~\cite{nipkow02isabelle}
in the project
repository.  Remarks, proof ideas and proof sketches, the arguments
labeled \textsc{[argued]} (in \S\ref{sec:interp} and
\S\ref{sec:compare}, at single passages of \S\ref{sec:sound} and
\S\ref{sec:related}, and in the introduction's summary) and everything labeled
\textsc{[predicted]} are not mechanized.

\paragraph{Method.}
The host is a deeply embedded object calculus.  Its terms are a
datatype of HOL, with de~Bruijn indices and one syntactic category,
and its rules are a step relation over proof lists, defined as the
disjunction of one predicate per kind of step (Definition~\ref{def:host}); $\Gamma \hstb{T}{B} \varphi$ says
that some valid proof list ends in the judgment.  A \emph{derivation}
in this paper is therefore a theorem of HOL that asserts the
existence of an object-level proof list.  The development does not
write such lists out.  It builds them through a layer of derived
rules: lemmas of HOL, each of which says that the judgments derivable
in a host are closed under some inference (hypothesis, weakening,
$\forall$-introduction at a fresh variable, number induction, rules
(I) and (E), the fixed-point rule), so that a derivation is assembled
in HOL in the manner of a natural-deduction proof, as in the two
derivations of \S\ref{sec:worked}.  A \emph{classical} statement is
any other theorem of HOL about the embedding: soundness for the
evaluation, an equality of two derivability relations, the
non-derivability of a sentence.  Deep embeddings with mechanized
metatheory, incompleteness theorems included, are established
practice~\cite{shankar94metamathematics,oconnor05essential,paulson15mechanised,popescu19formally},
and so are proof assistants that verify systems of their own
kind~\cite{harrison06towards,kumar16self,davis15reflective};
\S\ref{sec:related} says how the present development differs.

\paragraph{Sessions.}
\Cref{tab:sessions} maps the paper's sections to the sessions of the
development.  The host, its rules, the table predicate, the
evaluation and the soundness proof without an extra rule are in the
session \isn{RGA\_SRI}; the sessions named \isn{SIGA\_*} build on it.
Together these are 117 sessions with 681 theories and about 228
thousand lines.
The count leaves out the exploration session \isn{SIGA\_OP0}, the
statement session of Appendix~\ref{app:stmts} with the session that
collects its imports, and the sessions
outside this group that the paper also names, such as the two bridge
sessions of \S\ref{sec:compare} and the eight sessions of the
mechanization of section~4 of Buchholz 1987 (three at level~$1$, two
at every finite level, three at $\omega$).

\begin{table}[htb]
\centering
\small
\begin{tabular}{@{}p{0.27\linewidth}p{0.68\linewidth}@{}}
\toprule
Paper & Sessions\\
\midrule
\S\ref{sec:intro} & \isn{IGA\_Univ\_NotPG}\\
\S\ref{sec:ri}, \S\ref{sec:sound}
  & \isn{RGA\_SRI}, \isn{SIGA\_Base}, \isn{SIGA\_Meta},
    \isn{GML\_SRI\_RE}, \isn{SIGA\_Ctl}; for \cref{prop:slotgram},
    \isn{SIGA\_Ctl\_Slot}\\
\S\ref{sec:tables} (the parity table), \S\ref{sec:indrule}
  & \isn{SIGA\_Ctl\_Strat}\\
Appendix~\ref{app:mech} & \isn{SIGA\_Stmt\_Avoid}\\
\S\ref{sec:using} & \isn{SIGA\_UserKit}\\
\S\ref{sec:veblen}, \S\ref{sec:four}
  & \isn{SIGA\_Veblen}, \isn{SIGA\_BH}, \isn{SIGA\_OT},
    \isn{SIGA\_Univ}, \isn{SIGA\_OT\_Univ}, \isn{SIGA\_Levels\_Fin},
    \isn{SIGA\_Levels\_OTQ}, \isn{OTQ\_Direct}, \isn{SIGA\_Sep},
    \isn{SIGA\_Sep\_Own}, \isn{SIGA\_Sep\_Own2}; for
    \cref{prop:bh1}, \isn{SIGA\_BH\_B87}\\
\S\ref{sec:table}
  & \isn{SIGA\_Table}, \isn{SIGA\_Table\_Levels},
    \isn{SIGA\_Table\_Truth0}, \isn{SIGA\_Table\_Own},
    \isn{SIGA\_Table\_RE}, \isn{SIGA\_Sep\_Own\_Sc},
    \isn{SIGA\_Goedel2\_Tab}\\
\S\ref{sec:conIGA} & \isn{SIGA\_Truth0}; for \cref{prop:rfn},
    \isn{SIGA\_Truth0\_Rfn}\\
\S\ref{sec:goedel}, \S\ref{sec:family}
  & \isn{SIGA\_Goedel2}, \isn{SIGA\_Goedel2\_Tab}, \isn{SIGA\_Chk}, \isn{SIGA\_Family},
    \isn{SIGA\_Family\_Sep}, \isn{SIGA\_Family\_Union}, and the sessions of the generated truth
    term and its fold\\
\S\ref{sec:level}, \S\ref{sec:open}
  & \isn{SIGA\_Leveled\_Table}, \isn{SIGA\_Leveled\_Bound},
    \isn{SIGA\_Leveled\_Sep}, \isn{SIGA\_Leveled\_Lane},
    \isn{SIGA\_Leveled\_Open}, \isn{SIGA\_Leveled\_Bd}\\
\S\ref{sec:lanecnf}
  & \isn{SIGA\_Leveled\_Table} (the laws of a comparison term),
    \isn{SIGA\_Leveled\_Bound}, \isn{SIGA\_Leveled\_Sep} (the
    parametric forms),
    \isn{SIGA\_Leveled\_BdMot}, \isn{SIGA\_Leveled\_Cell},
    \isn{SIGA\_Leveled\_Code}, \isn{SIGA\_Leveled\_Cross},
    \isn{SIGA\_LvlNot\_P0}, \isn{SIGA\_Levels\_CNF},
    \isn{SIGA\_OT} (the order of the codes);
    for \cref{prop:classmem}, \isn{SIGA\_TC0\_Mem}, and for
    \cref{prop:classall,prop:classset}, \isn{SIGA\_TC0\_Set}; for
    part~4 of \cref{prop:classset}, the induction along the order, the
    sentences of \cref{thm:open} at codes and the proper inclusion at
    $\cdn{\omega}$ and $\cdn{\omega+1}$, \isn{SIGA\_Leveled\_Close}; with
    the definitions of \isn{SIGA\_TC0} and the facts of that session
    that the appendix proofs cite (\S\ref{app:lvl-cnf})\\
\S\ref{sec:decided}
  & \isn{SIGA\_Decided}, \isn{SIGA\_Decided\_Eq},
    \isn{SIGA\_Decided\_Sat}\\
\S\ref{sec:interp}, \S\ref{sec:compare}, Appendix~\ref{app:hydra}
  & \isn{IGA\_OT\_Bridge}, \isn{IGA\_Veblen\_PCNF}, \isn{SIGA\_Calib}, \isn{SIGA\_B87},
    \isn{SIGA\_B87\_Union}, \isn{SIGA\_B87W}, \isn{SIGA\_B87W\_Gen},
    \isn{SIGA\_B87W\_Term}, \isn{SIGA\_B87W\_Emb}, \isn{SIGA\_B87\_Cite},
    \isn{SIGA\_Interp\_Gate}, \isn{SIGA\_Interp},
    \isn{SIGA\_Interp\_Adm}, \isn{SIGA\_Interp\_CV5}, \isn{ID1\_Gate}, \isn{ID1\_Sec3},
    \isn{ID1\_Inf}, \isn{IDV\_Fin}, \isn{IDV\_Inf}, \isn{IDW\_Gate}, \isn{IDW\_Fin}, \isn{IDW\_Inf}\\
Appendix~\ref{app:stmts} & \isn{SIGA\_Paper\_Statements}\\
\bottomrule
\end{tabular}
\caption{Principal sessions, by section.  Further sessions stand
behind cited facts and are not listed.}
\label{tab:sessions}
\end{table}

\paragraph{Trust base.}
What a reader has to trust is Isabelle/HOL, the definitions of
\S\ref{sec:ri} and \S\ref{sec:eval} as Appendix~\ref{app:stmts} prints
them, and the statements printed there.
Section~\ref{sec:artifact} names the Isabelle version, the reported
defects of its kernel, the build command, the build time and the
hardware.
The following was checked by a text search over the sources.  Of
the sessions of the repository's session file, exactly one turns on
the option \texttt{quick\_and\_dirty}, under which Isabelle accepts
unfinished proofs; that session is not among the sessions of this
paper, nor among the sessions they import, directly or indirectly.
The theories of the session \isn{RGA\_SRI}, of the sessions named
\isn{SIGA\_*} and of the thirteen further sessions of
\cref{tab:sessions} contain no \texttt{sorry}, no \texttt{oops} and
no \texttt{axiomatization}.  Outside the repository these sessions
import only the sessions \isn{HOL} and \isn{HOL-Library} of the
Isabelle distribution.  The only oracle declarations in these
theories are the ones by which the checks described below test that
their oracle check can fire.  The search covers the theory files of the
named sessions; for the 72 further sessions of the repository that they build
on (those of \rga and \iga among them) it covers the session options,
and a search of their theory texts finds no \texttt{sorry} and no
\texttt{axiomatization} command either.  It finds \texttt{oops}
commands in the theories of one of them, the base session of the
repository; an \texttt{oops} abandons a proof attempt and stores no
theorem.

\paragraph{How statements are printed.}
The session \isn{SIGA\_Paper\_Statements} consists of one generated
theory that proves and defines nothing: for each fact that the paper
shows it contains a command that prints the fact's statement, in the
context of the locale that states it.  The theory is generated from a
list of names by the script
\texttt{hol/SIGA\_Paper\_Statements/tools/gen.py} of the repository.
An external tool cuts the resulting document into the snippets that
this paper includes, and the resulting snippet file is part of the
paper's sources in the repository
(\texttt{doc/siga/snips.tex}),
and the script \texttt{doc/siga/tools/genstmts.py} generates the list
and the two indexes of Appendix~\ref{app:stmts}, checking that every
name it prints exists among the snippets.  A fact stated
inside a locale is printed twice where the paper uses both forms: in
its context, with the locale's notation, and in its \emph{exported
form}, with the locale's predicate as a hypothesis and every constant
spelled out.  Appendix~\ref{app:stmts} marks the exported forms.

\paragraph{What a derivation theorem certifies, and the checks.}
A statement $\Gamma \hst{T} \varphi$ is a HOL proposition: a proof
list of the host exists.  HOL could in principle establish such a
proposition by a semantic detour, for instance from the completeness
theorem of the host.  The proposition would be just as true: the checks described
here do not add to the truth of any statement.  What they certify is
provenance, namely how the proof of the HOL theorem was built: by the
derived rules, and not through the host's own semantics or through
a stronger rule.  Two headline derivations, of $\ConIGA$ at the
truth-constant table (\cref{thm:conIGA}) and of the step of the
family (part~1 of \cref{thm:family}), are not built rule by rule
throughout.  Two families of closed equations in them, the values of
compiled primitive recursive functions at numerals and the values of
the well-formedness reader at quoted terms, are obtained in HOL from
\rga's completeness for closed computations (\isn{rga.cmp\_eq\_num},
\isn{rga.iWft\_closed}).  A walk that reads the statement of every
node of the dependency cone, and not its name (session
\isn{SIGA\_Stmt\_Avoid}), confirms that \rga's evaluation of closed
terms enters those two derivations only below these two facts, and
that no node of the three cones it walks mentions the host's
evaluation, \rga's witnessed evaluation or the omega-model; the third
cone is that of the Veblen headline (\cref{thm:veblen}), no node of
which mentions any of the evaluation constants on the walk's list.
The list also contains the judgment-level constants (truth, hypothesis
satisfaction and the judgment) of \rga's evaluation of closed terms, of
its witnessed evaluation and of the omega-model, and the walk fails at
the cones of \rga's soundness theorem and of the consistency theorems of
the host and of the host with the fixed-point rule (live controls), so
none of these theorems lies in the three cones it walks.  It does not
list the judgment-level constants of the certificate-parametric
evaluation or those of an abstract omega-model; for these the reading
``not through a soundness theorem'' rests on the name-based checks
described next.  To support the reading of the headline statements as
derivations that were built by the rules, with the exception just
stated, each session with a
headline derivation contains a check theory that runs in the build.
A check theory walks the dependency cone of the headline's proof,
the theorems on which the proof depends as Isabelle's proof-term
machinery records them (proof terms for simply typed higher-order
logic are the subject of~\cite{berghofer00proof}), and
fails the build when the cone contains an oracle, or a fact from an
\emph{avoid list} of semantic and classical facts (soundness, the
host's evaluation, consistency and omega-model facts; in the sessions of
\S\ref{sec:acc} and \S\ref{sec:conIGA} also the bivalence rules of the \iga paper,
and in several of them HOL well-foundedness of the order); it checks that named rules occur
(for instance rules (I) and (E), and the fixed-point rule); and it
contains live controls, cases at which the check must fail.  The
statements of \S\ref{sec:veblen} that the Veblen headline does not
use the added grammar clause, and of \S\ref{sec:four} that the
headlines for $\ltbh$, $\ltk k$ and $\ltw$ use it, are
results of these checks.  The statement of \S\ref{sec:indrule} that
the variant derivation of $0=1$ in the extended hosts uses no step of
rule (E) is a result of such a check as well (session
\isn{SIGA\_Ctl\_Strat}).  What the build enforces is this: the
lemmas by which a derivation takes a step of rule (E), at the level
of proof lists and at the level of judgments, and the facts of
the first derivation that use them, are absent from the dependency
cones of the two variant theorems, and a walk through the cones finds
the defining clause of rule (E) cited by one named fact only, the monotonicity of the step relation, which is in the dependency cone
of every theorem about derivability in a host, through the host's
instance.  The defining clause is therefore present in
these cones, and its absence is not claimed.  One weakness is
on record: some live controls test the format of names and not the
depth of the walk.

\paragraph{Notation.}
\Cref{tab:notation} relates the paper's notation to the Isabelle
constants.

\begin{table}[htb]
\centering
\small
\begin{tabular}{@{}p{0.22\linewidth}p{0.73\linewidth}@{}}
\toprule
Paper & Isabelle\\
\midrule
$\ri{\kc k}{\vec t}{b}$ & \isn{sri\_F}~$k$~$\mathit{ts}$~$b$\\
$\Gamma \hstb{T}{B} \varphi$
  & \isn{prf\_derives.entails (sri\_host.sri\_derives}~$E$~$\mathit{ar}$~$\mathit{ante}$~%
    \isn{(sri\_tab.sgf\_gfix}~$E$~$\mathit{ar}$\isn{)}~$B$\isn{)}~$\Gamma$~$\varphi$\\
$\Gamma \hst{T} \varphi$ & the same at $B = (\lambda\_\,\_.\,[\,])$,
  the empty bound list; this is the host of Definition~\ref{def:host}\\
$\Gamma \hstrb{T}{B} \varphi$
  & the same with \isn{sri\_tab.sdt\_gfixR}~$E$ as the extra rule\\
$\Gamma \igad \varphi$ & \isn{prf\_derives.entails gi.derives}~$\Gamma$~$\varphi$\\
$\Acc_R$, $\WF(R)$ & \isn{trmAcc}~$R$ (in some statements
  \isn{sri\_acc}~$R$), \isn{trmWF trmNatD}~$R$\\
$\ltv$, $\ltbh$, $\ltk k$, $\ltw$, $\ltq$
  & \isn{vOp}, \isn{bOpC}, \isn{oOpCK}~$k$, \isn{oOpC},
    \isn{sgq\_R} (printed unfolded as \isn{pkR (pjLtIdx otqVIdx otq3Idx)})\\
$\ltn$ & \isn{sri\_ltR}\\
$\Tpd$, $\Tv$, $\Tbh$, $\Ttr$
  & the constants $\{10\}$ or $\{10, 11\}$ with \isn{sgf\_pred\_ante},
    \isn{sgv\_ante}, \isn{sgb\_ante}, \isn{c3\_ante}\\
$\Tu$, $\Tl$, $\Tq$
  & \isn{rku\_E}, \isn{rku\_ar}, \isn{rku\_ante}; $\{10,\ldots,13\}$
    with \isn{sgl\_ar0} and \isn{sgl\_ante0}, resp.\ \isn{sgq\_ante0}\\
$\Tn n$ & \isn{stwE}~$n$, \isn{stwAr}, \isn{stwAnte}\\
$\Tlv$, $\Ba a$, $\Cona a$
  & $\{10, 11\}$ with \isn{lvnAr}, \isn{lvnAnte lvnKU lvnKH};
    \isn{lvnB}~$a$; \isn{lvnCon}~$a$\\
$\ltc$, $\ltcr$ & \isn{sri\_cnfR}, \isn{sri\_cnf\_lt}\\
$\Tlc$, $\Bc a$, $\Conc a$
  & $\{10, 11\}$ with \isn{lvnAr},
    \isn{lvgAnte sri\_cnfR (lvgKU sri\_cnfR) (lvgKH sri\_cnfR)};
    \isn{lvgB sri\_cnfR}~$a$; \isn{lvgCon sri\_cnfR}~$a$\\
$\cdn{n}$, $\cdn{\omega}$, $\cdn{\omega+1}$
  & \isn{veb\_code (vfin}~$n$\isn{)},
    \isn{veb\_code (VPhi VZ (vfin 1) VZ)},
    \isn{veb\_code (VPhi VZ (vfin 1) (vfin 1))}\\
$\cln{u}{c}$, $\clp{c}{y}$, $\Setz$, $\cset$, $\Vl{u}$
  & \isn{tc0\_tc}~$u$~$c$, \isn{tc0\_W}~$c$~$y$, \isn{tc0\_Set},
    \isn{tc0\_cS}, \isn{tc0\_tc}~$u$~\isn{tc0\_cS}; the equation
    $0 = 1$ of \cref{prop:classset} is \isn{tc0\_bot}\\
$\Tc$, $\Tcq$
  & \isn{sc\_E}, \isn{sc\_ar}, \isn{sc\_ante sc\_A0 (snd sc\_P0)},
    resp.\ \isn{sc\_ante sc\_AQ sc\_RQ}\\
$\ConIGA$, $\Sn n$
  & \isn{ConIGA}; the sentence in the conclusion of
    \isn{rga.stw\_step} at $n$ (no name in the sources)\\
$\Wri{\kc k}$ & \isn{sgf\_accW} in the locale \isn{sgf\_ex}\\
$\lv(\kc k)$, the rank & the table's parameter \isn{lv} (\isn{rk} in the
  guard judgment)\\
$\gdj{N}{M}{r,\beta}{t}$ & \isn{sri\_gd}~$\mathit{slt}$~$\mathit{sR}$~$E$~$\mathit{rk}$~$\mathit{ar}$~$r$~$\beta$~$N$~$M$~$t$\\
$\models_L c$ & $\exists s.$ \isn{rko}~$L$~$\mathit{Kp}$~$s$~$c$~$\{\!|\mathit{True}|\!\}$, with $\mathit{Kp}$ the admitted constants\\
$\LevT_{(r,\beta)}$, $\Lev$, $\lhd$, $\mathrm{lev}_r$
  & \isn{sri\_T}, \isn{sri\_L}, \isn{sri\_lex}, \isn{sri\_lev}; the evaluation of the host is \isn{rkT}\\
the bare rules & \isn{sct\_derives}\\
$\Tin$, $\Tout$ & \isn{lvw\_SinS}, \isn{lvw\_SoutS}\\
\bottomrule
\end{tabular}
\caption{Notation and Isabelle constants.}
\label{tab:notation}
\end{table}

\section{The Consolidated Table in Detail}
\label{app:ctable}

This appendix supplements \S\ref{sec:table}.

\paragraph{Codes.}
The constants are the numbers $k \ge 1000$.  The number $k - 1000$ is
read as a nested pair code with five fields: a \emph{kind}, the code
of a formula \emph{template}, an \emph{arity}, a \emph{rank} (the
value $\lv(\kc k)$ of Definition~\ref{def:table}), and a free tag that keeps apart codes of equal
content.  A rank is itself a pair of a subrank and an \emph{order
identifier}, which names the order that the levels of a leveled
constant of that rank use.  Every field is read from the code in HOL;
no slot value selects a template.

\paragraph{Kinds.}
A \emph{plain} constant has its template at the slots as antecedent
and qualifies by the third alternative of the accessibility
condition: the template mentions only constants of lower rank.  A
\emph{leveled} constant has positive arity, reads its first slot as
its level, and has the generated antecedent
$\Acc_{R}(t_1) \wedge \text{template}$, with $R$ the package's
comparison term at the constant's rank; it qualifies by the second
alternative.  One further kind is reserved in the coding for a truth
constant for the whole system; nothing of it is built, and every
constant of that kind has the antecedent $0 = 1$.  A last kind is
void in every version and serves as the target of the renaming in
part~3 of \cref{thm:ctable}.

\paragraph{Good codes and versions.}
A code is \emph{good} when it is well-formed for its kind (the
template field is the code of a term whose free variables are among
the slots; for a leveled constant, the order identifier of its rank
is assigned and the template satisfies the guard judgment at the
constant's rank with the first slot as level slot) and every table
constant mentioned in the template is itself good or void.  A
mentioned constant's code occurs inside the template's code and is
therefore smaller, so goodness is a recursion on codes.  A
\emph{version} of the table is a set of assigned identifiers together
with an order package.  Assigning a further identifier keeps every
antecedent of the smaller version, which is what part~3 of
\cref{thm:ctable} rests on.  The default version $\Tc$ is the
version at the identifiers and package of \isn{sc\_A0} and
\isn{sc\_P0}.  The literal statements for this appendix are printed
in Appendix~\ref{app:stmts}.

\section{The Hydra Readings}
\label{app:hydra}

Buchholz states his independence result in two forms: for a sequence
of terms of his notation system, and for a hydra game on labeled
trees~\cite{buchholz87independence}.  \S\ref{sec:compare} uses the
sentence about terms.  This appendix records what the development
has about the game with labels up to $\omega$.  The corresponding
facts for finite labels are among the further results of the
development (Appendix~\ref{app:omitted}).

In the game, a hydra is a finite labeled tree; at each round Hercules
chops the rightmost head and the hydra answers by growing, in a way
that depends on a number, the answer.  Buchholz's sentence fixes the
answers $1, 2, 3, \ldots$.  The development works with a more general
sentence, in which the answers come from a \emph{strategy}: a
primitive recursive function, given by its index $g$, of the round
and the current state.

\begin{itemize}
\item \emph{A derivation in the host at $\Tq$, one for each strategy}
  (\isn{rga.bzw\_uniG}).  For every index $g$, the host at the
  own-terms table derives a sentence that says: from every start
  code, it is not the case that every round leaves the second
  component of the state nonzero.  This is a family of derivations
  indexed in HOL, one per $g$, and not one sentence that quantifies
  over strategies.  The strategy reads the round and the whole
  current state, which includes an auxiliary component of the coding
  beside the term.  At the strategy that gives Buchholz's answers and
  at his start, \rga derives the sentence of \S\ref{sec:compare} from
  this one (\isn{rga.bzw\_lit\_of\_uniG}).  The same derivations exist
  at the consolidated table $\Tcq$ (\isn{rga.bzw\_uniG\_sc}).
\item \emph{Classical readings} (\isn{rga.bzw\_uniG\_reading\_dec},
  \isn{rga.bzw\_uniG\_reading}, \isn{rga.bzw\_uniG\_reading\_tree},
  \isn{rga.bzw\_unguarded}).  At every start code that passes a
  decided guard, the matrix of the sentence holds at round $j$
  exactly when a HOL port of Buchholz's battle, with Hercules at the
  rightmost head and the hydra answering by $g$, started at the
  decoded term, has ended after $j$ rounds.  Every term that is valid
  in the development's notation system and whose top summands all
  have level $0$, and every hydra whose term is valid there, has such
  a code.  Codes that fail the guard satisfy the matrix trivially.
\item \emph{Classical termination}.  In HOL, every battle that starts
  from a hydra whose term is valid in the development's notation
  system ends, whatever the answers
  (\isn{bzw\_valid\_terminates}); the same holds for terms valid there
  with all top summands at level $0$
  (\isn{b87w\_valid\_terminates}).
\end{itemize}

The scope of these statements is narrower than that of the source in
three ways.  They are about hydras whose term is valid in the
development's notation system, not about every labeled tree;
Buchholz's theorem that every hydra dies is not ported.  The
derivations in the host cover strategies given by an index, not
arbitrary answer sequences.  And the existential of the derived
sentence is a negated universal.  The identification of the HOL port
with the game of the source is argued, as in \S\ref{sec:compare}.

The literal statements for this appendix are printed in
Appendix~\ref{app:stmts}.

\section{Further Results in the Development}
\label{app:omitted}

The development contains further results that this version of the
paper does not present.  \Cref{tab:omitted} lists them by name, with
one line each, so that a reader of the sources can place them.  None
of them is used in a proof idea of the main text except where the
text says so.

\begin{table}[H]
\centering
\small
\begin{tabular}{@{}p{0.36\linewidth}p{0.59\linewidth}@{}}
\toprule
Fact (session) & States\\
\midrule
\isn{bzh\_bridge}, \isn{bzh\_valid\_terminates} (\isn{SIGA\_Hydra})
  & classical: the hydra game with finite labels and its bridge to
    the step on terms\\
\isn{rga.bzh\_uniG}, \isn{rga.bzh\_litG\_univ} (\isn{SIGA\_Hydra})
  & derivations in hosts: hydra sentences with finite labels, with
    guarded starts and strategies given by an index\\
\isn{rga.sgcw\_reading}, \isn{rga.bzw\_reading} (\isn{SIGA\_B87W},
  \isn{SIGA\_B87W\_Hydra})
  & classical: readings of the sentence at $\omega$ against HOL ports
    of the source's sequence and game\\
\isn{b87s\_bij}, \isn{b87s\_lt\_iff}, \isn{b87s\_fs\_iff}
  (\isn{SIGA\_B87W\_Sum})
  & classical: Buchholz's terms in sum form, with a bijection to the
    development's terms that commutes with order and step\\
\isn{sri\_prf\_soundO}, \isn{sri\_shape\_lfp},
  \isn{rga.sri\_tab\_re\_fin}, \isn{sri\_tab\_lv.sgf\_fin\_support},
  \isn{rga.rku\_fin\_support} (\isn{SIGA\_Upper},
  \isn{SIGA\_Upper\_RE})
  & classical: the five mechanized parts of the upper-bound argument
    of \S\ref{sec:compare}; the argument itself is not mechanized
    (\isn{rga.sri\_tab\_re\_fin} is also cited in \S\ref{sec:pg})\\
\isn{c3x\_det}, \isn{c3x\_excl}, \isn{c3x\_H\_fwd}, \isn{c3x\_H\_bwd},
  \isn{c3x\_claws\_all} (\isn{SIGA\_Truth\_*})
  & determinacy, exclusivity, head steps and clause laws of the
    generated truth term of \S\ref{sec:family}, at every host
    context\\
\isn{c3x\_fk.c3x\_hCon} (\isn{SIGA\_Fold})
  & the generic fold over a host's checker, used for
    \cref{thm:family}\\
\isn{c3x\_cnvG.cvg\_transfer} (\isn{SIGA\_Guarded})
  & a rule inside one host that passes from the truth atom of a
    longer list of constants to the truth atom of a shorter list, at
    codes that a guard accepts; used for \cref{thm:family}, and
    printed in Appendix~\ref{app:stmts}\\
\isn{sgf\_host.sgc\_ConRGA\_of\_gentzen}
  (\isn{SIGA\_Calib})
  & the instance of part~2 of \cref{prop:calib} at \rga's own checker,
    a conditional on a reduction procedure\\
\isn{rga.scl\_B87\_uni} (\isn{SIGA\_Table\_Levels})
  & the uniform termination sentence derived in the host at $\Tc$\\
\bottomrule
\end{tabular}
\caption{Further results of the development, not presented in this
version of the paper.}
\label{tab:omitted}
\end{table}

\clearpage
\section{Proofs}
\label{app:proofs}

\providecommand{\hdj}[4]{#3 \rhd^{#1}_{#2} #4}          %
\providecommand{\vlj}[4]{#3 \Downarrow^{#1}_{#2} #4}    %
\providecommand{\tru}{\mathsf{tt}}
\providecommand{\fls}{\mathsf{ff}}
\providecommand{\acc}{\mathsf{wfp}}                     %
\providecommand{\hds}[2]{#1\langle #2\rangle}           %
\providecommand{\appentR}{\Vdash}                       %

\sloppy

This appendix gives proofs in mathematical English that follow the
mechanized proofs step by step.  Every lemma carries the name of the
Isabelle fact that the lemma transcribes, so that each step can be compared
with the checked text.  Two kinds of steps are compressed, and the
text says so where a compression occurs.  The first kind is
\emph{bookkeeping}: step indices and the sizes of certificates, the
de~Bruijn representation of bound variables, well-formedness side
goals, and the passage between a context and its image under a
substitution.  The second kind is a case of an induction that repeats
a case already shown; such a case gets one sentence with its reason.
All statements are classical, theorems of HOL about the host, unless
a derivation inside a system is named.  A statement that passes from
the derivability of some judgments to the derivability of another is
such a theorem of HOL, and is called an \emph{admissible rule of the
host}; its label is \textsc{[classical; an admissible rule of the
host]}, with the host replaced by a target calculus or by a class of
hosts where the statement is about one.  The label
\textsc{[derived, in the host]} is kept for one derivation, or one
judgment, of the host that depends on no hypothesis about
derivability; a family of such judgments indexed by numbers, by
contexts or by bound lists that admit introduction keeps this label.
A statement that ties a derivation of \rga to a fact of HOL is
labeled \textsc{[classical; derivations in RGA]}.

\paragraph{The sections.}
The sections stand in the order of the main text.  The following
sections give proofs in full, in the sense of the paragraph above:
soundness and consistency of the host (\S\ref{app:pf-sound});
completeness and the value congruence, with the corollaries of
soundness and completeness (\S\ref{app:pf-complete}); the empty
table, proof-groundedness, enumerability and the scan criterion
(\S\ref{app:s4-top}); the strictness control
(\S\ref{app:pf-strict}); the controls of the hypotheses of
soundness, the parity table, the induction-rule
control and the control for the slot restriction of the grammar
(\S\ref{app:pf-ctl}, \S\ref{app:pf-lit},
\S\ref{app:pf-indrule}, \S\ref{app:pf-slotgram}), with each
derivation of $0 = 1$ as numbered lines; the derived rules for induction along a table constant and
the worked example (\S\ref{app:kit-top}); the Veblen theorem
(\S\ref{app:veb}), of which part~2 is imported from the \iga
development; \iga's consistency sentence at the truth-constant
table and second incompleteness at a host (\S\ref{app:tr-conIGA},
\S\ref{app:tr-g2}), with the faithfulness of a host's checker
summarized by its named facts (\S\ref{app:tr-faithful}); the family of tables
and the union table (\S\ref{app:fam-family}); and decided
antecedents (\S\ref{app:dec}).  Four sections are \emph{proof
sketches}: the four further notation orders
(\S\ref{app:four-top}), the consolidated table
(\S\ref{app:ct-top}), the level table and its lane
(\S\ref{app:lvl-top}), and the mechanized facts of the comparison
section (\S\ref{app:cmp-top}).  A proof sketch restates each result
with its hypotheses and its Isabelle name, names the key lemma and
gives the structure of the mechanized proof with each step tied to a
named fact; it transcribes no case of an induction.  Every section
ends with a subsection ``What is not shown''.

The order departs from the main text in four places.  The scan
criterion (\cref{prop:scan}) is stated in \S\ref{sec:rows} and
proved in \S\ref{app:s4-scan}, with the other facts about tables.
The strictness control stands before the controls of
\cref{thm:controls}, because their derivations are carried out in
the copy of the rules that \S\ref{app:pf-strict} defines.  The
parity table, which the main text introduces in \S\ref{sec:tables},
stands here with the induction-rule control of \S\ref{sec:indrule},
after the other controls.  The control for the slot restriction,
which the main text states with the grammar in \S\ref{sec:gfix},
stands last among the controls (\S\ref{app:pf-slotgram}).

\paragraph{Isabelle names.}
Every Isabelle name of this appendix is written with its qualifier,
as the index of Appendix~\ref{app:stmts} writes it.  The qualifier
is the context in which the theories declare the name: \isn{rga.}
for a fact or a definition of the context \isn{rga} of \rga's
syntax and rules (\isn{rga\_syntax.} for the definitions of the
syntax alone, which \isn{rga} extends), and the name of a locale for
a fact or a definition that is declared inside the locale, for
instance \isn{sri\_tab.} (a table), \isn{sri\_host.} (a host),
\isn{sgf\_host.} (a host with the fixed-point rule) and
\isn{gcalc\_gfix.} (a calculus with \iga's fixed-point rule).  A
host locale whose name ends in the digit $0$ (\isn{sri\_host0},
\isn{sri\_hostv0}, \isn{sgf\_host0}, \isn{sgf\_hostG0}) fixes the
empty bound list,
and one whose name ends in the letter \isn{v} a valued order
package.  A name without a qualifier is declared at the top level,
outside every locale; the text says so where a section first uses
such a name.  The names of locales, of theories and of sessions
carry no qualifier.  Two kinds of names are written as the
mechanized proofs write them.  The rules of \rga (\isn{ir\_hyp},
\isn{ir\_disjE1} and the other names that begin with \isn{ir\_})
are assumptions and facts of the calculus locales
(\isn{gcalc\_sig} and its extensions); a host has them, and the other
facts of these locales, through the interpretation \isn{kS}, and
they are written without a qualifier, in particular in the
derivation tables, or with the prefix \isn{kS.}; where a rule of
another calculus locale is meant, its locale is the qualifier.  An
assumption of any other locale is written with the locale as
qualifier, or without one where the text names the locale.

\subsection{Soundness and consistency of the host}
\label{app:pf-sound}

This section proves \cref{thm:sound} and \cref{lem:lvldown}.
Throughout, an order package with comparison terms $R_r$ and readings
$\prec_r$ and a table $T = (E, \ar, \lv, \ante)$ over the package are
fixed.  Each lemma that assumes a valued package says so; the other
lemmas hold at every table.

\subsubsection{What the notation of the main text hides}
\label{app:pf-hidden}

The mechanized statements have parameters that the main text does
not display.
\begin{itemize}
\item \emph{The extra rule and the bound list.}  The step relation of
  the host has a parameter $X$ for an extra rule and a parameter for a
  bound list (Definition~\ref{def:host}).  The proofs of this section
  are carried out at the empty bound list and at an arbitrary extra
  rule $X$ that is monotone in the proof list and preserves
  well-formedness.  The host of the main text is the instance where
  $X$ is the fixed-point rule, and \S\ref{app:pf-fix} treats that
  instance.  \S\ref{app:pf-cons} returns to the bound list.
\item \emph{Proof lists.}  A \emph{proof list} is a finite list of
  judgments $\Gamma \vdash c$.  The list is \emph{valid} when each
  entry follows by one step of the host from entries that come
  earlier in the list (\isn{kS.valid}).  A judgment is
  \emph{derivable}, written $\Gamma \hst{T} c$ or $\Gamma \vdash c$
  when the table is clear, when some valid proof list contains the
  judgment.
  Contexts are finite sets of terms.
\item \emph{The step index and the size of a certificate.}  The
  evaluation is indexed by a number $s$, the \emph{step index}, and a
  certificate (a proof list) that a clause consults has a code of
  size at most $s$.  The index and the size bound play no part in the
  argument below beyond the choice of a large enough index when a
  value is assembled, and the text omits the index where no step
  depends on the index.
\item \emph{The admitted constants.}  Besides the relation $L$, the
  evaluation has a second parameter $K$, a set of constants of $E$,
  the \emph{admitted} constants.  A rule-implication at a constant
  outside $K$ has no value.  The main text writes $\models_L$ for the
  evaluation at all constants.
\end{itemize}
A term is \emph{well-formed} when it is well-formed in the extended
language (\isn{rga\_syntax.wftx}~$E$), and a context is well-formed when its
members are.  For a term $b$ with a distinguished variable, $b[u]$
is the result of substituting $u$ for that variable; in the
mechanization the distinguished variable is the de~Bruijn index $0$
and $b[u]$ is \isn{rga\_syntax.bsub}~$u$~$b$.  The numeral of a number $n$ is
$\bar n$.

\subsubsection{The evaluation}
\label{app:pf-eval}

\begin{defi}[The certificate evaluation; \isn{sri\_host.rkh}, \isn{sri\_host.rko}]
\label{def:app-eval}
Fix a relation $L$ between ranks and terms and a set $K \subseteq E$.
A \emph{head} is one of $\lambda b$, $\mathsf R$, $\mathsf R\,g$,
$\mathsf R\,g\,h$, $\cA$, or $\hds{\kc k}{t_1, \ldots, t_j}$ for a
constant $\kc k \in E$ and $j \le \ar(\kc k)$ terms, the slots
collected so far.  A \emph{value} is a number; the two \emph{truth values} $\tru$ and $\fls$ are the numbers $1$ and $0$, and a term is \emph{true} when it has the value $1$.  Two relations are defined by one simultaneous
inductive definition: $\hdj{L,K}{s}{t}{w}$, ``$t$ has the head $w$'',
and $\vlj{L,K}{s}{t}{v}$, ``$t$ has the value $v$''.  Every clause
concludes at the index $s+1$ from premises at the index $s$; the
clauses are stated without the index.

\emph{Head clauses.}
\begin{enumerate}
\item[(H1)] $\lambda b$, the recursor $\mathsf R$ and the quantifier
  combinator $\cA$ are their own heads.
\item[(H2)] If $t$ has the head $\mathsf R$ then $t \cdot g$ has the
  head $\mathsf R\,g$; if $t$ has the head $\mathsf R\,g$ then
  $t \cdot h$ has the head $\mathsf R\,g\,h$.
\item[(H3)] If $t$ has the head $\lambda b$ and $b[u]$ has the head
  $w$, then $t \cdot u$ has the head $w$.
\item[(H4)] If $t$ has the head $\mathsf R\,g\,h$, then $t \cdot m$
  has the head of $g$ when $m$ has the value $0$, and the head of
  $h \cdot \bar k \cdot (\mathsf R \cdot g \cdot h \cdot \bar k)$
  when $m$ has the value $k+1$.
\item[(H5)] A constant $\kc k \in K$ has the head $\hds{\kc k}{}$.
  If $t$ has the head $\hds{\kc k}{\vec t\,}$ with fewer than
  $\ar(\kc k)$ slots, then $t \cdot u$ has the head
  $\hds{\kc k}{\vec t, u}$.
\end{enumerate}

\emph{Value clauses.}
\begin{enumerate}
\item[(V1)] $0$ has the value $0$; $S\,a$ has the value $n+1$ when
  $a$ has the value $n$; $a = b$ has the value $\tru$ ($=1$) if $m = n$ and $\fls$ ($=0$) otherwise, when $a$ and $b$ have the values $m$ and $n$.
\item[(V2)] $\neg a$ has the value $\tru$ when $a$ has the value
  $\fls$, and $\fls$ when $a$ has $\tru$.  $a \vee b$ has the value
  $\tru$ when $a$ has the value $\tru$, also when $b$ has the value
  $\tru$, and $\fls$ when both have the value $\fls$.
\item[(V3)] If $t$ has the head $\lambda b$ and $b[u]$ has the value
  $v$, then $t \cdot u$ has the value $v$.  The recursor has the two
  value clauses that correspond to (H4).
\item[(V4)] If $t$ has the head $\cA$, a valid proof list contains
  $x\NN \vdash u \cdot x$ for a variable $x$ not free in $u$, and
  for every number $n$ the term $u \cdot \bar n$ has the value $\tru$
  at some index, then $t \cdot u$ has the value $\tru$.
\item[(V5)] If $t$ has the head $\cA$, a valid proof list contains
  $\emptyset \vdash \neg(u \cdot \bar\imath)$ for a number $i$, and
  $u \cdot \bar\imath$ has the value $\fls$ at some index, then
  $t \cdot u$ has the value $\fls$.
\item[(V6)] If $t$ has the head $\hds{\kc k}{t_1, \ldots, t_n}$ with
  $n = \ar(\kc k)$, each $t_i$ has a number $n_i$ as value, a valid
  proof list contains $\ante(\kc k, \vec{\bar n}) \vdash b$, and
  \[
     L\bigl(\lv(\kc k), \ante(\kc k, \vec{\bar n})\bigr)
     \quad\text{implies}\quad
     b \text{ has the value } \tru \text{ at some index,}
  \]
  then $t \cdot b$ has the value $\tru$.
\end{enumerate}
Write $\models_{L,K} c$ when $\vlj{L,K}{s}{c}{\tru}$ for some $s$.
\end{defi}

The rule-implication $\ri{\kc k}{\vec t}{b}$ is the term
$\kc k \cdot t_1 \cdots t_n \cdot b$ (\isn{sri\_tab.sri\_F}), so that (H5)
collects its slots and (V6) is the value clause~\eqref{eq:clause} of
the main text.  The three premises of (V6) after the head are the
three requirements listed there; the third is called the
\emph{semantic half} of the clause below, and the proof list the
\emph{certificate}.  $\models_L$ of the main text is
$\models_{L,E}$.

\paragraph{Why the definition is legitimate.}
The definition recurses on nothing: the two relations are the least
relations closed under the clauses, for each fixed $L$ and $K$.  An
inductive definition of this kind exists when every premise of every
clause is monotone in the relations being defined.  The premises of
(V4) and (V5) about proof lists speak of the derivability relation
of the host, which is defined before the evaluation and does not
mention the evaluation.  The one implication among the premises is the semantic
half of (V6), and its hypothesis is the fixed relation $L$, not the
relation being defined; the relation being defined occurs only in
the conclusion of the implication.  The universal premise of (V4)
quantifies over numbers and is monotone.  The proofs below use the
rule induction that the inductive definition provides: to show that a property holds
of every head and value judgment, show that each clause preserves
the property.  In the clauses (V4) and (V6) the induction hypothesis
is then available at every witness $u \cdot \bar n$, and for $b$
under the hypothesis $L(\lv(\kc k), \ante(\kc k, \vec{\bar n}))$.

\begin{lem}[Basic facts of the evaluation; \isn{sri\_host.rko\_mono},
\isn{sri\_host.rkh\_det}, \isn{sri\_host.rko\_unique}, \isn{sri\_host.rko\_numI},
\isn{sri\_host.rko\_num\_inv}, \isn{sri\_host.rkh\_kI}]
\label{lem:app-basic}
\vp{classical}
For all $L$ and $K$:
\begin{enumerate}
\item A head or value judgment at the index $s$ holds at every
  larger index.
\item A term has at most one head and at most one value.
\item The numeral $\bar n$ has the value $n$ and no other value.
\item A head $\hds{\kc k}{\vec t\,}$ occurs only for $\kc k \in K$.
\item Each clause can be read backward: a value of $\neg a$,
  $a \vee b$, $a = b$, $S\,a$ or $t \cdot u$ comes from the premises
  of one of the clauses for a term of that form
  (\isn{sri\_host.rko\_not\_inv}, \isn{sri\_host.rko\_or\_inv}, \isn{sri\_host.rko\_eq\_inv},
  \isn{sri\_host.rko\_app\_inv}).
\end{enumerate}
\end{lem}

\paragraph{Proof.}
Part~1 is a rule induction in which every clause is reapplied at the
larger index.  Part~2 is a rule induction on one derivation, with the other derivation
universally quantified in the statement (\isn{sri\_host.rkh\_det\_excl}, \isn{sri\_host.rko\_unique\_excl}): the form
of the term fixes the clause except at an application, where the
head of the function part, unique by the induction hypothesis, fixes
the clause; the clauses (V4) and (V5) cannot both apply, because the
witness of (V5) would have the values $\tru$ and $\fls$.  Parts~3
and~4 are inductions on $n$ and on the head derivation.  Part~5 is
case analysis on the last clause.  None of these proofs uses a
property of the table or of the package.

\subsubsection{The order on pairs and the level evaluation}
\label{app:pf-level}

Let $\acc(\prec_r)$ be the accessible part of $\prec_r$: the least
set that contains a number whenever it contains all its
$\prec_r$-predecessors (\isn{sri\_ord.sri\_accs}).  The symbol $\acc$, for
``well-founded part'', denotes a set of numbers defined in HOL; it
is not the accessibility atom $\Acc_Q$ of the main text, which is a
term of the language.  The order on pairs of the
main text is
\[
  (r', \beta') \lhd (r, \beta)
  \quad\text{iff}\quad
  r' < r, \ \ \text{or}\ \ r' = r,\ \beta' \prec_r \beta
  \text{ and } \beta \in \acc(\prec_r)
  \qquad (\text{\isn{sri\_ord.sri\_lex}}).
\]

\begin{lem}[The pair order is well-founded; \isn{sri\_ord.sri\_ltw\_wf},
\isn{sri\_ord.sri\_lex\_wf}]
\label{lem:app-wf}
\vp{classical}
At every order package, with no hypothesis on the relations
$\prec_r$, the relation $\lhd$ is well-founded.
\end{lem}

\paragraph{Proof.}
Fix $r$ and let $\beta' \prec^{\mathrm a}_r \beta$ mean
$\beta' \prec_r \beta$ and $\beta \in \acc(\prec_r)$
(\isn{sri\_ord.sri\_ltw}).  Every number $\beta$ is accessible for
$\prec^{\mathrm a}_r$.  If $\beta \notin \acc(\prec_r)$, then $\beta$
has no $\prec^{\mathrm a}_r$-predecessor.  If
$\beta \in \acc(\prec_r)$, argue by induction on the accessibility of
$\beta$ for $\prec_r$: every $\prec^{\mathrm a}_r$-predecessor of
$\beta$ is a $\prec_r$-predecessor, hence in $\acc(\prec_r)$ and
accessible for $\prec^{\mathrm a}_r$ by the induction hypothesis.  So
$\prec^{\mathrm a}_r$ is well-founded.  The relation $\lhd$ is the
lexicographic product of the order of the numbers on ranks with the
relations $\prec^{\mathrm a}_r$, and is well-founded by induction on
the rank and, inside that induction, well-founded induction on
$\prec^{\mathrm a}_r$.

\medskip
A \emph{presentation} of a term $\psi$ at the rank $r$ is a constant
$\kc k \in E$ with $\lv(\kc k) = r$ and numbers $\vec n$ of length
$\ar(\kc k)$ with $\ante(\kc k, \vec{\bar n}) = \psi$
(\isn{sri\_host.sri\_node}).  The \emph{level} of the presentation is $n_1$,
and $0$ when $\ar(\kc k) = 0$ (\isn{sri\_host.sri\_sv}).  The canonical level
$\mathrm{lev}_r(\psi)$ is defined in the main text
(\isn{sri\_host.sri\_lev}): the least number among the $\prec_r$-minimal levels
of presentations of $\psi$ at $r$; if no level is minimal, the least
level; if there is no presentation, $0$.

\begin{lem}[Canonical levels; \isn{sri\_host.sri\_lev\_ex}, \isn{sri\_ord.sri\_accs\_min},
\isn{sri\_host.sri\_lev\_min}, \isn{sri\_ord.sri\_accs\_down}]
\label{lem:app-lev}
\vp{classical}
At every order package:
\begin{enumerate}
\item If $\psi$ has a presentation at $r$, then $\psi$ has a
  presentation at $r$ whose level is $\mathrm{lev}_r(\psi)$.
\item A set of numbers that has a member in $\acc(\prec_r)$ has a
  $\prec_r$-minimal member.
\item If $\psi$ has a presentation at $r$ whose level is in
  $\acc(\prec_r)$, then no level $m$ of a presentation of $\psi$ at
  $r$ satisfies $m \prec_r \mathrm{lev}_r(\psi)$.
\item A $\prec_r$-predecessor of a member of $\acc(\prec_r)$ is in
  $\acc(\prec_r)$.
\end{enumerate}
\end{lem}

\paragraph{Proof.}
Part~1 holds because in each of the first two cases of the definition
the canonical level is a least member of a nonempty set of levels of
presentations.  Part~2 is an induction on the accessibility of the
member $x$: if $x$ is not minimal in the set, a predecessor of $x$
is in the set, and the induction hypothesis applies to that
predecessor.  For part~3, part~2 applied to the set of levels shows
that the set of minimal levels is not empty, so the first case of the
definition applies and $\mathrm{lev}_r(\psi)$ is a minimal level.
Part~4 is the definition of the accessible part.

\medskip
Truth at a pair is defined by well-founded recursion along $\lhd$
(\isn{sri\_host.sri\_T}, by HOL's recursion operator applied to the functional
\isn{sri\_host.sri\_TF}), and \cref{lem:app-wf} is what makes the recursion
equation hold.

\begin{lem}[The recursion equation; \isn{sri\_host.sri\_T\_unf}]
\label{lem:app-unf}
\vp{classical}
For every pair $(r, \beta)$ and term $\psi$,
\[
  \LevT_{(r,\beta)}(\psi)
  \quad\text{iff}\quad
  \models_{L_{(r,\beta)},\,K_r} \psi ,
\]
where $K_r = \{\kc j \in E : \lv(\kc j) \le r\}$ and
$L_{(r,\beta)}(r', \psi')$ holds iff
$(r', \mathrm{lev}_{r'}(\psi')) \lhd (r, \beta)$ implies
$\LevT_{(r', \mathrm{lev}_{r'}(\psi'))}(\psi')$
(\isn{sri\_host.sri\_Lat}).  The level evaluation is
$\Lev(r, \psi) \equiv \LevT_{(r, \mathrm{lev}_r(\psi))}(\psi)$
(\isn{sri\_host.sri\_L}).
\end{lem}

\paragraph{Proof.}
The functional consults its argument only at pairs below $(r,\beta)$,
so the unfolding theorem of well-founded recursion applies.  The
resulting equations are the equations~\eqref{eq:level} of the main
text.

\medskip
The \emph{evaluation of the host} is the evaluation at the parameter
$\Lev$ and all constants (\isn{sri\_host.rkT}); $\models c$ abbreviates
$\models_{\Lev,E} c$.

\subsubsection{Antitonicity and level-up}
\label{app:pf-up}

\begin{lem}[Antitone in $L$, monotone in $K$; \isn{sri\_host.sri\_anti}]
\label{lem:app-anti}
\vp{classical}
Let $K \subseteq K'$, and let $L'(r, \psi)$ imply $L(r, \psi)$ for
all $r$ and $\psi$.  Then a head or value judgment with the
parameters $L, K$ holds with the parameters $L', K'$ at the same
index.
\end{lem}

\paragraph{Proof.}
Rule induction on the judgment with the parameters $L, K$.  Every
clause other than (H5), (V4) and (V6) is reapplied to the induction
hypotheses.  (H5) uses $K \subseteq K'$.  In (V4) the certificate is
kept and the witnesses come from the induction hypothesis.  In (V6)
the head and the slot values come from the induction hypothesis and
the certificate is kept.  For the semantic half assume
$L'(\lv(\kc k), \ante(\kc k, \vec{\bar n}))$.  Then
$L(\lv(\kc k), \ante(\kc k, \vec{\bar n}))$ holds, the semantic half
of the given clause makes $b$ true with the parameters $L, K$, and
the induction hypothesis makes $b$ true with the parameters
$L', K'$.

\begin{cor}[Level-up; \isn{sri\_host.sri\_T\_up}, \isn{sri\_host.sri\_L\_up},
\isn{sri\_host.sri\_lvl\_up}]
\label{cor:app-up}
\vp{classical}
At every table, $\LevT_{(r,\beta)}(\psi)$ implies $\models \psi$; in
particular $\Lev(r, \psi)$ implies $\models \psi$.
\end{cor}

\paragraph{Proof.}
By \cref{lem:app-unf}, $\psi$ is true with the parameters
$L_{(r,\beta)}$ and $K_r$.  $K_r \subseteq E$, and
$\Lev(r', \psi')$ implies $L_{(r,\beta)}(r', \psi')$, because the
conclusion of the implication that defines $L_{(r,\beta)}$ is
$\Lev(r', \psi')$.  \Cref{lem:app-anti} gives $\models \psi$.  The
proof uses no table condition and no property of the package.

\subsubsection{Guarded terms keep their values}
\label{app:pf-guard}

The guard judgment $\gdj{N}{M}{r,\beta}{t}$ is
Definition~\ref{def:gd}.  Below, ``$t$ is guarded at $(r, \beta)$''
means $\gdj{\emptyset}{\emptyset}{r,\beta}{t}$.  The rank $r$ and the
level $\beta$ are fixed in this subsection and omitted from the
judgment, which is written $\gdj{N}{M}{}{t}$.  The subsection first
proves the syntactic facts about the judgment, among them the
substitution theorem, and then the semantic lemma that gives the
subsection its name.

\paragraph{The syntactic layer.}
The facts of this paragraph are about the judgment as an inductive
definition; they use that the comparison term $R_r$ of the package is
closed and well-formed and that the constants of $E$ are distinct
from \rga's term constructors (the first bookkeeping condition of a
table), and nothing else.  A term $a$ is \emph{low in $M$}
(\isn{rga.sri\_low}) when $a$ is a variable of $M$ or a numeral $\bar n$
with $n \prec_r \beta$; a term that is low in $\emptyset$ is a
numeral below $\beta$.  In the mechanization variables are
de~Bruijn indices: a constructor that binds $e$ variables shifts the
two sets by $e$ in the rule (\textsc{op}), so that the bound
variables are in neither set, and the rules (\textsc{all}) and
(\textsc{inst}) shift the sets by one and add the index $0$ to $N$.
The text writes named variables, and the shifts are bookkeeping.

\begin{lem}[First facts of the guard judgment; \isn{rga.sri\_gd\_mono},
\isn{rga.sri\_gd\_empty\_any}, \isn{sri\_cod.sri\_gd\_num}, \isn{rga.sri\_gd\_ok}]
\label{lem:app-gd0}
\vp{classical}
\begin{enumerate}
\item If $\gdj{N}{M}{}{t}$, $N \subseteq N'$ and $M \subseteq M'$,
  then $\gdj{N'}{M'}{}{t}$.  In particular a term that is guarded
  satisfies $\gdj{N}{M}{}{t}$ for all $N$ and $M$.
\item If every constant of $E$ that occurs in $t$ has rank below
  $r$, then $\gdj{N}{M}{}{t}$ for all $N$ and $M$.  In particular
  $\gdj{N}{M}{}{\bar n}$ for every numeral.
\end{enumerate}
\end{lem}

\paragraph{Proof.}
Part~1 is a rule induction on the judgment: every rule is reapplied
at the larger sets, since its side conditions are memberships in $N$
or $M$, lowness in $M$ (which passes to a larger set), and
conditions that do not mention the sets.  Part~2 is an induction on
the term $t$, for all $N$ and $M$: a variable is guarded by
(\textsc{var}); a term $f(t_1, \ldots, t_n)$ is guarded by
(\textsc{op}), whose side condition is the hypothesis at $f$ and
whose premises are the induction hypotheses at the shifted sets.  A
numeral is built from $0$ and $S$, which are not in $E$.

\begin{defi}[Admissible substitution; \isn{rga.sri\_sc}]
\label{def:app-sc}
A substitution $f$ of terms for variables is \emph{admissible from
$(N, M)$ to $(N', M')$} when for every variable $v$:
\begin{itemize}
\item if $v \in N$, then either $f(v)$ is a variable $w \in N'$,
  with $w \in M'$ in case $v \in M$; or $f(v)$ is a numeral
  $\bar k$, with $k \prec_r \beta$ in case $v \in M$;
\item if $v \notin N$, then $f(v)$ is guarded
  ($\gdj{\emptyset}{\emptyset}{}{f(v)}$).
\end{itemize}
\end{defi}

A bound variable of the guard discipline is thus sent to a bound
variable or to a numeral, and a mark is kept or is made true by the
numeral; any other variable may be replaced by any guarded term.

\begin{lem}[Admissible substitutions; \isn{rga.sri\_sc\_lift},
\isn{rga.sri\_sc\_bind}, \isn{rga.sri\_sc\_mark}, \isn{rga.sri\_sc\_markn},
\isn{rga.sri\_low\_subst}]
\label{lem:app-sc}
\vp{classical}
Let $f$ be admissible from $(N, M)$ to $(N', M')$.
\begin{enumerate}
\item Under the binders of a constructor, $f$ extended by the
  identity at the bound variables is admissible from $(N, M)$ to
  $(N', M')$.
\item For a variable $y$ bound by \textup{(\textsc{all})} or
  \textup{(\textsc{inst})}, $f$ extended by $y \mapsto y$ is admissible from
  $(N \cup \{y\}, M)$ to $(N' \cup \{y\}, M')$.
\item If $x \in N$ and $f(x)$ is a variable $w$, then $f$ is
  admissible from $(N, M \cup \{x\})$ to $(N', M' \cup \{w\})$.
\item If $x \in N$ and $f(x)$ is a numeral $\bar k$ with
  $k \prec_r \beta$, then $f$ is admissible from
  $(N, M \cup \{x\})$ to $(N', M')$.
\item If $M \subseteq N$ and $a$ is low in $M$, then $f(a)$ is low
  in $M'$.
\end{enumerate}
\end{lem}

\paragraph{Proof.}
Each part unfolds \cref{def:app-sc}.  In parts~1 and~2 a bound
variable is sent to itself, which is guarded by (\textsc{var}) in
part~1 and is a variable of $N' \cup \{y\}$ in part~2; for the other
variables the condition is the hypothesis.  In the mechanization
the images $f(v)$ are lifted under the binders, and the proof uses
that lifting preserves the judgment at the empty sets
(\isn{rga.sri\_gd\_lift0}, by rule induction; a low term is unchanged by
the lift) and that $R_r$ is closed; this is the de~Bruijn form of
the remark that the bound variables are chosen apart from the free
variables of the images.  In part~3 the condition changes at $x$
only: $f(x) = w$ is a variable, so $w \in N'$ by the hypothesis at
$x \in N$, and the new mark of $x$ is matched by the new mark of
$w$; at the other variables $M' \subseteq M' \cup \{w\}$.  In
part~4 the new mark of $x$ is matched by $k \prec_r \beta$.  In
part~5, if $a$ is a variable $x \in M$, then $x \in N$ and $f(x)$
is a variable of $M'$ or a numeral below $\beta$; if $a$ is a
numeral below $\beta$, then $f(a) = a$.

\begin{lem}[The substitution theorem; \isn{sri\_cod.sri\_gd\_subst}]
\label{lem:app-gdsubst}
\vp{classical}
If $\gdj{N}{M}{}{t}$, $M \subseteq N$, and $f$ is admissible from
$(N, M)$ to $(N', M')$, then $\gdj{N'}{M'}{}{f(t)}$, where $f(t)$ is
the result of the simultaneous substitution.
\end{lem}

\paragraph{Proof.}
Rule induction on $\gdj{N}{M}{}{t}$, for all $f$, $N'$ and $M'$.
The hypothesis $M \subseteq N$ holds again at every premise, because
a rule enlarges $M$ only by a variable of $N$.  The comparison term
$R_r$ and numerals are closed and unchanged by $f$.

\textup{(\textsc{var}).}  $t$ is a variable $x$.  If $x \in N$, then
$f(x)$ is a variable, guarded at $(N', M')$ by (\textsc{var}), or a
numeral, guarded by \cref{lem:app-gd0}(2).  If $x \notin N$, then
$f(x)$ is guarded at the empty sets, hence at $(N', M')$ by
\cref{lem:app-gd0}(1).

\textup{(\textsc{op}).}  $t = g(t_1, \ldots, t_n)$.  By
\cref{lem:app-sc}(1) the induction hypothesis applies to every
argument, and (\textsc{op}) is reapplied; its side condition speaks
of $g$ only.

\textup{(\textsc{all}), (\textsc{inst}).}  By \cref{lem:app-sc}(2) the
induction hypothesis gives
$\gdj{N', y}{M'}{}{f(b)}$, and the rule is reapplied; the numeral
argument of (\textsc{inst}) is unchanged.

\textup{(\textsc{self}).}  $t = \kc j \cdot a$ with $a$ low in $M$.
The constant is unchanged, $f(a)$ is low in $M'$ by
\cref{lem:app-sc}(5), and the rule is reapplied.

\textup{(\textsc{lt}).}  $t = \neg R_r(x, \bar\beta) \vee t_0$ with
$x \in N$, and the induction hypothesis is available for $t_0$ at
$(N, M \cup \{x\})$.  If $f(x)$ is a variable $w$, then $w \in N'$,
\cref{lem:app-sc}(3) and the induction hypothesis give
$\gdj{N'}{M', w}{}{f(t_0)}$, and (\textsc{lt}) at $w$ gives the
claim.  If $f(x)$ is a numeral $\bar k$, the image of $t$ is
$\neg R_r(\bar k, \bar\beta) \vee f(t_0)$, and the claim follows by
(\textsc{lt}$_{\mathrm n}$): if $k \not\prec_r \beta$ by its first
alternative, without the induction hypothesis; if
$k \prec_r \beta$ by its second alternative, from
\cref{lem:app-sc}(4) and the induction hypothesis.

\textup{(\textsc{lt}$_{\mathrm n}$), (\textsc{eq}$_{\mathrm n}$).}
The literal is closed and unchanged.  The first alternative of the
premise does not mention the term; the second is carried over by
the induction hypothesis.  The rule is reapplied.

\textup{(\textsc{eq}).}  $t = \neg(x = a) \vee t_0$ with $x \in N$,
$a$ low in $M$, and the induction hypothesis for $t_0$ at
$(N, M \cup \{x\})$.  By \cref{lem:app-sc}(5), $f(a)$ is low in
$M'$.  If $f(x)$ is a variable $w \in N'$, \cref{lem:app-sc}(3) and
the induction hypothesis give $\gdj{N'}{M', w}{}{f(t_0)}$, and
(\textsc{eq}) at $w$ and $f(a)$ gives the claim.  Let $f(x)$ be a
numeral $\bar k$.  By \cref{lem:app-sc}(4) and the induction
hypothesis,
\[
  (\ast)\qquad k \prec_r \beta \quad\text{implies}\quad
  \gdj{N'}{M'}{}{f(t_0)} .
\]
If $f(a)$ is a variable $y \in M'$, the image
$\neg(\bar k = y) \vee f(t_0)$ is guarded by
(\textsc{eq}$_{\mathrm s}$), whose premise
``$k \not\prec_r \beta$ or $\gdj{N'}{M'}{}{f(t_0)}$'' is $(\ast)$.
If $f(a)$ is a numeral $\bar p$ with $p \prec_r \beta$, the image
$\neg(\bar k = \bar p) \vee f(t_0)$ is guarded by
(\textsc{eq}$_{\mathrm n}$), whose premise
``$k \ne p$ or $\gdj{N'}{M'}{}{f(t_0)}$'' holds: if $k = p$, then
$k \prec_r \beta$ and $(\ast)$ applies.

\textup{(\textsc{eq}$_{\mathrm s}$).}
$t = \neg(\bar m = y) \vee t_0$ with $y \in M$, hence $y \in N$, and
with the premise ``$m \not\prec_r \beta$ or $\gdj{N}{M}{}{t_0}$''.
If $f(y)$ is a variable $w$, then $w \in M'$, and
(\textsc{eq}$_{\mathrm s}$) at $w$ gives the claim, the second
alternative being carried over by the induction hypothesis.  If
$f(y)$ is a numeral $\bar k$, then $k \prec_r \beta$, and the image
$\neg(\bar m = \bar k) \vee f(t_0)$ is guarded by
(\textsc{eq}$_{\mathrm n}$): if $m = k$, then $m \prec_r \beta$, so
the premise holds by its second alternative, and the induction
hypothesis gives $\gdj{N'}{M'}{}{f(t_0)}$.

\medskip
The last three cases are the reason why the judgment has the three
rules with a numeral in the literal: substituting a numeral for a
bound variable turns an instance of (\textsc{lt}), (\textsc{eq}) or
(\textsc{eq}$_{\mathrm s}$) into an instance of a numeral rule, and
the numeral rules are stated with exactly the alternatives that the
substitution produces.

\begin{lem}[Syntactic facts of the guard judgment;
\isn{sri\_cod.sri\_gd\_app0}, \isn{sri\_cod.sri\_gd\_or0}, \isn{sri\_cod.sri\_gd\_bsub},
\isn{sri\_cod.sri\_gd\_inst}, \isn{sri\_cod.sri\_gd\_c\_inv}, \isn{rga.sri\_gd\_ok}]
\label{lem:app-gd}
\vp{classical}
Fix $r$ and $\beta$.
\begin{enumerate}
\item If $t \cdot u$ is guarded at $(r,\beta)$, one of four cases
  holds.  \emph{Componentwise:} $t$ and $u$ are guarded.
  \emph{Universal:} $t = \cA$, $u = \lambda y.\,b$ and
  $\gdj{\{y\}}{\emptyset}{r,\beta}{b}$.  \emph{Instance:}
  $t = \lambda y.\,b$, $u = \bar k$ and
  $\gdj{\{y\}}{\emptyset}{r,\beta}{b}$.  \emph{Self:} $t$ is a
  constant $\kc j \in E$ with $\lv(\kc j) = r$ and
  $\ar(\kc j) > 0$, and $u = \bar k$ with $k \prec_r \beta$.
\item If $a \vee b$ is guarded at $(r,\beta)$, then $a$ is guarded
  and one of three cases holds: $b$ is guarded; or
  $a = \neg R_r(\bar k, \bar\beta)$ with $k \not\prec_r \beta$; or
  $a = \neg(\bar m = \bar k)$ with $m \ne k$.
\item If $\lambda y.\,b$ and $u$ are guarded, then $b[u]$ is guarded.
  If $\gdj{\{y\}}{\emptyset}{r,\beta}{b}$, then $b[\bar n]$ is
  guarded for every number $n$.
\item If a constant $\kc k \in E$, as a term by itself, is guarded,
  then $\lv(\kc k) < r$.
\item A term all of whose constants from $E$ have rank below $r$ is
  guarded at $(r, \beta)$ for every $\beta$.
\end{enumerate}
\end{lem}

\paragraph{Proof.}
Parts~1, 2 and~4 are case analyses of the last rule of the
derivation; a rule whose conclusion has another form than the term
at hand does not apply.

\emph{Part~1} (\isn{rga.sri\_gd\_app\_inv} at the empty sets).  The
rules that conclude an application are four.  The rule
(\textsc{op}) at the constructor of application gives the
componentwise case; application binds no variable.  The rule
(\textsc{all}) gives the universal case, since $\forall y.\,b$ is
the term $\cA \cdot \lambda y.\,b$.  The rule (\textsc{inst}) gives
the instance case.  The rule (\textsc{self}) gives the self case,
since a term that is low in $\emptyset$ is a numeral below $\beta$
(\isn{rga.sri\_low\_empty}).

\emph{Part~2} (\isn{rga.sri\_gd\_or\_inv} at the empty sets).  The rules
that conclude a disjunction are (\textsc{op}) and the five rules
for a literal.  The rule (\textsc{op}) gives that $a$ and $b$ are
guarded.  The rules (\textsc{lt}) and (\textsc{eq}) have a premise
$x \in N$, and (\textsc{eq}$_{\mathrm s}$) a premise $y \in M$; the
sets are empty, and these rules do not apply.  The rule
(\textsc{lt}$_{\mathrm n}$) gives
$a = \neg R_r(\bar k, \bar\beta)$ and that $k \not\prec_r \beta$ or
$b$ is guarded, and the rule (\textsc{eq}$_{\mathrm n}$) gives
$a = \neg(\bar m = \bar k)$ and that $m \ne k$ or $b$ is guarded.
In the last two cases $a$ is guarded by \cref{lem:app-gd0}(2): the
literal is built from numerals, \rga's constructors and the
comparison term $R_r$, which is a term of \rga{} and contains no
constant of $E$ (\isn{sri\_cod.sri\_gd\_guard\_lt}, \isn{sri\_cod.sri\_gd\_guard\_eq}).

\emph{Part~3.}  If $\lambda y.\,b$ is guarded, the last rule is
(\textsc{op}) at the constructor $\lambda$, and its premise is that
$b$ is guarded, the bound variable being in neither set
(\isn{rga.sri\_gd\_lam\_inv}).  The substitution that maps $y$ to $u$
and is the identity elsewhere is admissible from
$(\emptyset, \emptyset)$ to $(\emptyset, \emptyset)$: no variable is
in $N = \emptyset$, and every image, $u$ or a variable, is guarded.
\Cref{lem:app-gdsubst} gives that $b[u]$ is guarded
(\isn{sri\_cod.sri\_gd\_bsub}).  For the second claim, the substitution that
maps $y$ to $\bar n$ is admissible from $(\{y\}, \emptyset)$ to
$(\emptyset, \emptyset)$: the variable $y \in N$ is sent to a
numeral and carries no mark.  \Cref{lem:app-gdsubst} gives that
$b[\bar n]$ is guarded (\isn{sri\_cod.sri\_gd\_inst}).

\emph{Part~4.}  A constant by itself is not an application, a
disjunction or a variable, so the last rule is (\textsc{op}) at the
constant, whose side condition is $\lv(\kc k) < r$.

\emph{Part~5} is \cref{lem:app-gd0}(2).

\paragraph{The semantic layer.}
The next lemma is the place where the value fact of a valued package
enters the development.

\begin{lem}[The values of guard literals; \isn{sri\_host.sri\_rga\_value},
\isn{sri\_hostv.sri\_R\_val\_host}, \isn{sri\_hostv.sri\_lt\_false\_val},
\isn{sri\_hostv.sri\_lt\_not\_false}, \isn{sri\_host.sri\_neq\_val}]
\label{lem:app-lit}
\vp{classical}
Let the package be valued.  For all $L$, $K$ and numbers $a$, $b$:
\begin{enumerate}
\item $R_r \cdot \bar a \cdot \bar b$ has the truth value of
  $a \prec_r b$ in the evaluation with the parameters $L, K$.
\item If $k \not\prec_r \beta$, then $\neg R_r(\bar k, \bar\beta)$
  has the value $\tru$ and does not have the value $\fls$.
\item If $m \ne k$, then $\neg(\bar m = \bar k)$ has the value $\tru$
  and does not have the value $\fls$; this part holds at every
  package.
\end{enumerate}
\end{lem}

\paragraph{Proof.}
The value fact of the package (Definition~\ref{def:package}) gives
the value of $R_r \cdot \bar a \cdot \bar b$ in \rga's certificate
evaluation.  Every value in \rga's evaluation is a value in the
evaluation of \cref{def:app-eval} at every $L$ and $K$: by rule
induction on \rga's evaluation, each clause of which is one of
(H1)--(H4), (V1)--(V5), and a proof list of \rga is a proof list of
the host.  The transfer proves part~1.  Parts~2 and~3 follow by
(V1), (V2) and the uniqueness of values.

\medskip
For a head $w$, say that $w$ is \emph{guarded at $(r,\beta)$}
(\isn{sri\_host.sri\_gdh}) when: $w = \lambda b$ and $\lambda b$ is guarded; or
$w = \mathsf R\,g$ or $\mathsf R\,g\,h$ and $g$, $h$ are guarded; or
$w$ is $\mathsf R$ or $\cA$; or $w = \hds{\kc k}{\vec t\,}$, every
$t_i$ is guarded, and either $\lv(\kc k) < r$, or
$\lv(\kc k) = r$, $\ar(\kc k) > 0$, the list $\vec t$ is not empty
and $t_1$ is a numeral $\bar n$ with $n \prec_r \beta$.  Say that a
constant $\kc k$ with numbers $\vec n$ of length $\ar(\kc k)$ is
\emph{low at $(r, \beta)$} (\isn{sri\_host.sri\_lowN}) when $\lv(\kc k) < r$,
or $\lv(\kc k) = r$, $\ar(\kc k) > 0$ and $n_1 \prec_r \beta$.

\begin{lem}[Guarded evaluation; \isn{sri\_hostv.sri\_gd\_down}]
\label{lem:app-down}
\vp{classical}
Let the package be valued.  Fix a rank $r$, a number $\beta$,
relations $L^{\mathrm{top}}$ and $L^{\mathrm{low}}$, and a set $K$
that contains every constant of rank at most $r$.  Assume the
\emph{agreement hypothesis}: for every constant $\kc k \in E$ with
numbers $\vec n$ that is low at $(r,\beta)$,
\[
  L^{\mathrm{low}}\bigl(\lv(\kc k), \ante(\kc k, \vec{\bar n})\bigr)
  \quad\text{implies}\quad
  L^{\mathrm{top}}\bigl(\lv(\kc k), \ante(\kc k, \vec{\bar n})\bigr).
\]
Then for every term $t$ that is guarded at $(r, \beta)$:
\begin{enumerate}
\item if $t$ has the head $w$ with the parameters
  $L^{\mathrm{top}}, E$, then $t$ has the head $w$ with the
  parameters $L^{\mathrm{low}}, K$, and $w$ is guarded at
  $(r,\beta)$;
\item if $t$ has the value $v$ with the parameters
  $L^{\mathrm{top}}, E$, then $t$ has the value $v$ with the
  parameters $L^{\mathrm{low}}, K$.
\end{enumerate}
\end{lem}

\paragraph{Proof.}
One rule induction on the head and value judgments together, with
the parameters $L^{\mathrm{top}}, E$; the statement proved for each judgment is the
implication from the guardedness of its term.  Call the evaluation
with the parameters $L^{\mathrm{top}}, E$ the \emph{top} evaluation
and the one with $L^{\mathrm{low}}, K$ the \emph{low} evaluation.
The choice of a common index for several low judgments is
bookkeeping by \cref{lem:app-basic}(1).

\emph{(H1), (H2).}  The same clause applies in the low evaluation.
The head $\lambda b$ of the guarded term $\lambda b$ is guarded, and
in (H2) the collected terms are guarded because $t \cdot g$ is
guarded componentwise: the cases \emph{universal}, \emph{instance}
and \emph{self} of \cref{lem:app-gd}(1) give $t$ a form whose head is
not $\mathsf R$ or $\mathsf R\,g$, by the uniqueness of heads.

\emph{(H3), (V3): $t \cdot u$ with $t$ of head $\lambda b$.}  By
\cref{lem:app-gd}(1) and the uniqueness of heads there are two cases.
Componentwise: the induction hypothesis for $t$ gives the low head
$\lambda b$ and that $\lambda b$ is guarded; $u$ is guarded, so
$b[u]$ is guarded by \cref{lem:app-gd}(3), and the induction
hypothesis for $b[u]$ gives its low head or value.  Instance:
$t = \lambda b$ is its own head in the low evaluation, $b[\bar k]$ is
guarded by \cref{lem:app-gd}(3), and the induction hypothesis
applies to $b[\bar k]$.

\emph{(H4) and the recursor clauses of (V3).}  The term is guarded
componentwise, for the reason given at (H2).  The induction hypothesis gives the low head
$\mathsf R\,g\,h$ with $g$ and $h$ guarded and the low value of the
scrutinee $m$.  The term $g$, and the term
$h \cdot \bar k \cdot (\mathsf R \cdot g \cdot h \cdot \bar k)$
built from guarded terms by (\textsc{op}), are guarded, and the
induction hypothesis applies to both terms.

\emph{(H5).}  A constant $\kc k$ that is guarded by itself has
$\lv(\kc k) < r$ by \cref{lem:app-gd}(4), so $\kc k \in K$, the low
evaluation gives the head $\hds{\kc k}{}$, and that head is guarded.
For $t \cdot u$ with $t$ of head $\hds{\kc k}{\vec t\,}$ there are
two cases.  Componentwise: the induction hypothesis gives the low
head of $t$, guarded, and $u$ is guarded, so the head
$\hds{\kc k}{\vec t, u}$ is guarded; the condition on the first
slot is inherited when $\vec t$ is not empty, and when $\vec t$ is
empty the guarded head $\hds{\kc k}{}$ has $\lv(\kc k) < r$.  Self:
$t$ is a constant $\kc j$ of rank $r$ and positive arity and
$u = \bar n$ with $n \prec_r \beta$.  Then $\kc j \in K$ because
$\lv(\kc j) = r \le r$, the low evaluation gives $t$ the head
$\hds{\kc j}{}$ and $t \cdot u$ the head $\hds{\kc j}{\bar n}$, and
that head is guarded by its second alternative.  The case
\emph{self} is the one place where a constant of the rank $r$ itself
enters the low evaluation, and the constant enters with a first slot
below $\beta$.

\emph{(V1), (V2) at $\neg$.}  The subterms are guarded by
(\textsc{op}) and the same clause applies.

\emph{(V2), $a \vee b$ true through $a$.}  $a$ is guarded by
\cref{lem:app-gd}(2), and the induction hypothesis gives $a$ the low
value $\tru$.

\emph{(V2), $a \vee b$ true through $b$.}  By \cref{lem:app-gd}(2)
there are three cases.  If $b$ is guarded, the induction hypothesis
gives $b$ the low value $\tru$.  If
$a = \neg R_r(\bar k, \bar\beta)$ with $k \not\prec_r \beta$, the
right disjunct may mention anything and the induction hypothesis
does not apply to $b$; but $a$ has the low value $\tru$ by
\cref{lem:app-lit}(2), and the low evaluation makes the disjunction
true through its left disjunct.  If $a = \neg(\bar m = \bar k)$ with
$m \ne k$, the same argument applies by \cref{lem:app-lit}(3).

\emph{(V2), $a \vee b$ false.}  Both disjuncts are false in the top
evaluation.  The second and third cases of \cref{lem:app-gd}(2) are
impossible, because there $a$ would be a literal that does not have
the value $\fls$ (\cref{lem:app-lit}).  So $b$ is guarded, and the
induction hypothesis applies to $a$ and $b$.

\emph{(V4), (V5): $t \cdot u$ with $t$ of head $\cA$.}  Componentwise:
$u$ is guarded, each $u \cdot \bar n$ is guarded by (\textsc{op}),
and the induction hypothesis gives the low head of $t$ and the low
values of the witnesses.  Universal: $t = \cA$ is its own head, and
$u \cdot \bar n = (\lambda y.\,b) \cdot \bar n$ is guarded by
(\textsc{inst}), so the induction hypothesis gives the low values of
the witnesses.  In both cases the certificate of the top clause is
reused unchanged; a certificate is a proof list of the host and does
not depend on the parameters.

\emph{(V6): $t \cdot b$ with $t$ of head
$\hds{\kc k}{t_1, \ldots, t_n}$, $n = \ar(\kc k)$.}  The case
\emph{self} of \cref{lem:app-gd}(1) is impossible: there $t$ is a
constant of positive arity, whose head has no slots.  The cases
\emph{universal} and \emph{instance} are impossible by the
uniqueness of heads.  So $t$ and $b$ are guarded.  The induction
hypothesis gives the low head $\hds{\kc k}{\vec t\,}$, guarded, and
so each $t_i$ is guarded and has its value $n_i$ in the low
evaluation.  The certificate is reused.  The constant $\kc k$ with
$\vec n$ is low at $(r,\beta)$: if $\lv(\kc k) = r$, the guarded
head gives $\ar(\kc k) > 0$ and $t_1 = \bar m$ with
$m \prec_r \beta$, and $n_1 = m$ by \cref{lem:app-basic}(3).  For the
semantic half assume
$L^{\mathrm{low}}(\lv(\kc k), \ante(\kc k, \vec{\bar n}))$.  The
agreement hypothesis gives
$L^{\mathrm{top}}(\lv(\kc k), \ante(\kc k, \vec{\bar n}))$, the
semantic half of the top clause makes $b$ true in the top evaluation,
and the induction hypothesis, available under that hypothesis for
the guarded term $b$, makes $b$ true in the low evaluation.  Clause
(V6) applies in the low evaluation.

\medskip
The proof uses the valued package only through \cref{lem:app-lit}(2),
at a comparison literal on the left of a disjunction: in the case of a
disjunction true through its right disjunct, and in the case of a false
disjunction.
The orders $\prec_r$ are not assumed to be well-founded.

\subsubsection{The accessibility lemma}
\label{app:pf-acc}

For a closed term $Q$ the accessibility term is
$\Acc_Q \equiv \fix\,(\lambda w.\,\lambda x.\,\forall y.\,
\neg Q(y, x) \vee w \cdot y)$ as in \S\ref{sec:bg} (\isn{rga.sri\_acc},
textually \iga's term).  The next lemma reads a true accessibility
atom as accessibility in HOL.  Its proof is the only place in this
section where the witnesses of the clause (V4) are read as a fact
about numbers.

\begin{lem}[Accessibility; \isn{sri\_host.sri\_acc\_gen},
\isn{sri\_host.sri\_acc\_true}, \isn{sri\_host.sri\_acc\_conj\_gen}]
\label{lem:app-acc}
\vp{classical}
Fix $L$ and $K$, a closed term $Q$ and a relation $\rho$ on numbers
such that for all $n$, $a$ the term $Q \cdot \bar n \cdot \bar a$ has
the truth value of $\rho(n, a)$ in the evaluation with the
parameters $L, K$.  If $\models_{L,K} \Acc_Q \cdot \bar a$, then $a$
is in the accessible part of $\rho$.  The same conclusion holds if
$\models_{L,K} (\Acc_Q \cdot \bar a) \wedge \psi$ for some $\psi$.
\end{lem}

\paragraph{Proof.}
Let $u_a$ be the term $\lambda y.\,\neg Q(y, \bar a) \vee
\Acc_Q \cdot y$ (\isn{rga.sri\_accu}).  By rule induction on value
judgments, the following holds for every term $t$ with the value
$\tru$ (the motive \isn{rga.sri\_accM}):
\begin{enumerate}
\item[(a)] if $t = \Acc_Q \cdot \bar a$, then $a$ is accessible;
\item[(b)] if $t = \cA \cdot u_a$, then $a$ is accessible;
\item[(c)] if $t = u_a \cdot \bar n$ and $\rho(n, a)$, then $n$ is
  accessible;
\item[(d)] if $t = \neg Q(\bar n, \bar a) \vee \Acc_Q \cdot \bar n$
  and $\rho(n, a)$, then $n$ is accessible.
\end{enumerate}
The four forms are the terms on the path along which the evaluation
unfolds an accessibility atom, and each clause moves one form to the
next.

\emph{Clause (V3) at a head $\lambda b$.}  The term has the form (a)
or (c); the form (b) has the function part $\cA$, whose head is not
a $\lambda$.  In the form (a) the head of the fixed-point term
$\Acc_Q$ is its unfolded body (\isn{sri\_host.sri\_rkh\_acc}, unique by
\cref{lem:app-basic}(2)), and the instance $b[\bar a]$ is the term
$\cA \cdot u_a$ (\isn{rga.sri\_acc\_step1}, a syntactic identity that
uses that $Q$ is closed); the induction hypothesis in the form (b)
gives the claim.  In the form (c) the instance is the disjunction of
(d) (\isn{rga.sri\_acc\_step2}), and the induction hypothesis in the
form (d) gives the claim.

\emph{Clause (V4).}  The term has the form (b).  The premise of the
clause gives every $u_a \cdot \bar n$ the value $\tru$, with the
induction hypothesis in the form (c): every $n$ with $\rho(n, a)$ is
accessible.  Hence $a$ is accessible, by the definition of the
accessible part.

\emph{Clause (V2), true through the left disjunct.}  The term has the
form (d), and $\neg Q(\bar n, \bar a)$ has the value $\tru$, so
$Q(\bar n, \bar a)$ has the value $\fls$.  By the hypothesis of the
lemma and the uniqueness of values, $\rho(n, a)$ is false, and (d)
holds because its hypothesis fails.

\emph{Clause (V2), true through the right disjunct.}  The term has
the form (d), and the induction hypothesis in the form (a) for
$\Acc_Q \cdot \bar n$ gives that $n$ is accessible.

\emph{The other clauses.}  A term with the value $\tru$ by any other
clause has none of the four forms: the term is not an application or
a disjunction, or the term is an application whose function part has
a head ($\mathsf R\,g\,h$, or a constant with its slots) that the
function parts of (a), (b), (c) do not have.

The first claim of the lemma is the form (a).  For the second claim,
$\varphi \wedge \psi$ abbreviates
$\neg(\neg\varphi \vee \neg\psi)$, and reading (V2) backward three
times gives $\Acc_Q \cdot \bar a$ the value $\tru$.

\begin{cor}[Accessibility at the comparison terms;
\isn{sri\_hostv.sri\_acc\_R\_true}, \isn{sri\_hostv.sri\_acc\_conj}]
\label{cor:app-accR}
\vp{classical}
Let the package be valued.  For all $L$, $K$: if
$\models_{L,K} (\Acc_{R_r} \cdot \bar\beta) \wedge \psi$, then
$\beta \in \acc(\prec_r)$.
\end{cor}

\paragraph{Proof.}
\Cref{lem:app-acc} at $Q = R_r$, which is closed
(Definition~\ref{def:package}), and $\rho = {\prec_r}$; the hypothesis
on the values is \cref{lem:app-lit}(1).

\subsubsection{Level-down}
\label{app:pf-lvldown}

\begin{lem}[Level-down at a term without constants of the rank;
\isn{sri\_hostv.sri\_level\_down}]
\label{lem:app-leveldown}
\vp{classical}
Let the package be valued.  If every constant from $E$ in $\varphi$
has rank below $r$ and $\models \varphi$, then $\Lev(r, \varphi)$.
\end{lem}

\paragraph{Proof.}
By \cref{lem:app-gd}(5), $\varphi$ is guarded at $(r, 0)$.  Apply
\cref{lem:app-down} at the level $0$ with
$L^{\mathrm{top}} = \Lev$,
$L^{\mathrm{low}} = L_{(r, \mathrm{lev}_r(\varphi))}$ and $K = K_r$.
A constant $\kc k$ with numbers $\vec n$ that is low at $(r, 0)$ has
$\lv(\kc k) < r$, because no number is $\prec_r$-below $0$ in a
valued package.  The pair of its antecedent instance then lies below
$(r, \mathrm{lev}_r(\varphi))$ in $\lhd$ by the first alternative, so
$L^{\mathrm{low}}$ at that instance is $\Lev$ at that instance by
definition, and the agreement hypothesis holds.  The lemma gives
$\models_{L^{\mathrm{low}}, K_r} \varphi$, which is $\Lev(r, \varphi)$
by \cref{lem:app-unf}.

\medskip
\noindent\textbf{\Cref{lem:lvldown}} (Level-down;
\isn{sri\_hostv.sri\_lvl\_down}).
\vp{classical}
\emph{Let $T$ be a table over a valued order package, $\kc k$ a
constant of $T$ and $\vec n$ numbers of length $\ar(\kc k)$.  If
$\models \ante(\kc k, \vec{\bar n})$, then
$\Lev\bigl(\lv(\kc k), \ante(\kc k, \vec{\bar n})\bigr)$.}

\paragraph{Proof.}
Let $\psi = \ante(\kc k, \vec{\bar n})$, $r = \lv(\kc k)$ and
$\beta = \mathrm{lev}_r(\psi)$.  The pair $\kc k, \vec n$ is a
presentation of $\psi$ at $r$, so by \cref{lem:app-lev}(1) there is a
presentation $\kc k_0, \vec m$ of $\psi$ at $r$ whose level is
$\beta$.  The case distinction that follows is taken at the
presentation $\kc k_0, \vec m$, not at the given one.

\emph{Step 1: either $\beta \in \acc(\prec_r)$, or $\Lev(r,\psi)$
holds outright.}  If $\ar(\kc k_0) = 0$, then $\beta = 0$, and $0$ is
in $\acc(\prec_r)$ because no number is $\prec_r$-below $0$ in a
valued package (\isn{sri\_ordv.sri\_accs\_zero}).  If $\ar(\kc k_0) > 0$, then
$\beta = m_1$, and the accessibility condition of the table at
$\kc k_0$ gives three alternatives.
\begin{enumerate}
\item[(i)] $\prec_r$ is well-founded.  Then every number is in
  $\acc(\prec_r)$ (\isn{sri\_ord.sri\_accs\_wf}).
\item[(ii)] Every antecedent of $\kc k_0$ has the form
  $\Acc_{R_r}(t_1) \wedge \varphi$.  At the slots $\vec{\bar m}$ the
  form is $\psi = (\Acc_{R_r} \cdot \bar\beta) \wedge \varphi$.
  Since $\models \psi$, \cref{cor:app-accR} gives
  $\beta \in \acc(\prec_r)$.
\item[(iii)] The antecedents of $\kc k_0$ at numeral slots mention
  only constants of rank below $r$.  Then $\psi$ does, and
  \cref{lem:app-leveldown} gives $\Lev(r, \psi)$; the proof ends
  here.
\end{enumerate}

\emph{Step 2: the agreement hypothesis at $(r,\beta)$, for
$\beta \in \acc(\prec_r)$.}  Let $\kc k'$ with numbers $\vec n'$ be
low at $(r,\beta)$, let $\psi' = \ante(\kc k', \vec{\bar n}')$,
$r' = \lv(\kc k')$ and $\beta' = \mathrm{lev}_{r'}(\psi')$.  The
claim is $(r', \beta') \lhd (r, \beta)$.  If $r' < r$ the claim holds
by the first alternative of $\lhd$.  Otherwise $r' = r$,
$\ar(\kc k') > 0$ and $n'_1 \prec_r \beta$.  Then
$n'_1 \in \acc(\prec_r)$ by \cref{lem:app-lev}(4).  The pair
$\kc k', \vec n'$ is a presentation of $\psi'$ at $r$ with the
accessible level $n'_1$, so \cref{lem:app-lev}(3) gives
$n'_1 \not\prec_r \beta'$.  If $\beta' \not\prec_r \beta$ held, then
negative transitivity of the valued package would give
$n'_1 \not\prec_r \beta$, contrary to $n'_1 \prec_r \beta$.  So
$\beta' \prec_r \beta$, and with $\beta \in \acc(\prec_r)$ the claim
holds by the second alternative of $\lhd$.  By the definition of
$L_{(r,\beta)}$ in \cref{lem:app-unf}, the claim makes
$L_{(r,\beta)}(r', \psi')$ imply
$\LevT_{(r',\beta')}(\psi') = \Lev(r', \psi')$.

\emph{Step 3.}  By the guard condition of the table at the
presentation $\kc k_0, \vec m$, the term $\psi$ is guarded at
$(r, \beta)$ (\isn{sri\_host.sri\_ante\_gd}).  \Cref{lem:app-down} with
$L^{\mathrm{top}} = \Lev$, $L^{\mathrm{low}} = L_{(r,\beta)}$ and
$K = K_r$, whose agreement hypothesis is Step~2, turns
$\models \psi$ into $\models_{L_{(r,\beta)}, K_r} \psi$.  By
\cref{lem:app-unf} the low judgment is $\LevT_{(r,\beta)}(\psi)$,
which by the choice of $\beta$ is $\Lev(r, \psi)$.

\paragraph{Where the hypotheses are used.}
The guard condition is used in Step~3 only.  The accessibility
condition is used in Step~1 only.  The valued package is used in
four places: the value fact in \cref{lem:app-lit} (inside
\cref{lem:app-down}, and as the hypothesis of \cref{lem:app-acc} in
alternative~(ii)); negative transitivity in Step~2; and ``no number
is below $0$'' for the arity $0$ in Step~1 and in
\cref{lem:app-leveldown}.  Irreflexivity and transitivity of
$\prec_r$ are not used in this section.

\subsubsection{Facts from completeness and congruence}
\label{app:pf-compl}

The cases of rule (I) and of some of \rga's rules use completeness
(\cref{thm:complete}) and facts about the replacement of a term by a
term of the same value.  These facts are proved in
\S\ref{app:pf-complete}, before soundness in the order of proof and
without it; the following lemma lists them in the form in which the
soundness proof quotes them, each with the place of its proof.  Each
fact holds at every table (the bookkeeping conditions are the only
table conditions used), at the empty bound list, for every extra
rule $X$, every $L$ and every $K$.

\begin{lem}[\isn{sri\_host0.sri\_complete\_open}, \isn{sri\_host0.sri\_complete\_val},
\isn{sri\_host0.sri\_cong\_ante}, \isn{sri\_host.sri\_ante\_eq}, \isn{sri\_host0.sri\_vcr\_swap} with
\isn{sri\_host0.rko\_vcr\_ex}, \isn{sri\_host.sri\_hstep\_rko},
\isn{sri\_host.sri\_hstep\_rev\_rko}, \isn{sri\_host.sri\_tru\_N}]
\label{lem:app-compl}
\vp{classical}
\begin{enumerate}
\item \emph{Completeness.}  If $c$ is well-formed and
  $\models_{L,K} c$, then $\emptyset \vdash c$.
\item \emph{Completeness at values.}  If $t$ is well-formed and has
  the number $n$ as value, then $\emptyset \vdash t = \bar n$.
\item \emph{Congruence of antecedents.}  If the slots $\vec t$ of
  $\kc k \in E$ are well-formed and have the values $\vec n$, then
  $\models_{L,K} \ante(\kc k, \vec t\,)$ iff
  $\models_{L,K} \ante(\kc k, \vec{\bar n})$.
\item \emph{Equal slots} (an admissible rule of the host).  If
  $\Gamma \vdash s_i = t_i$ for every $i$ and
  $\Gamma \vdash \ante(\kc k, \vec s\,)$, then
  $\Gamma \vdash \ante(\kc k, \vec t\,)$.
\item \emph{Value congruence.}  If well-formed terms $x$ and $y$ have
  the same number as value, then replacing occurrences of $x$ by
  $y$ in a term preserves the value of the term.
\item \emph{Head steps.}  If $c$ reduces to $c'$ by one head step of
  the extended language, then $c$ and $c'$ have the same values.
\item $t\NN$, which is the term $t = t$, is true iff $t$ has a number
  as value.
\end{enumerate}
\end{lem}

\paragraph{Proof.}
Parts~1 and~2 are \cref{thm:complete} in the form proved in
\S\ref{app:pf-cmp}.  Part~3 is \cref{cor:app-congante}.  Part~4 is
\cref{lem:app-eqtr}(1).  Part~5 is the swap,
\cref{lem:app-vcr}(2), with the congruence theorem,
\cref{lem:app-cong}(2); the precise sense of ``replacing
occurrences'' is the relation of \cref{def:app-vcr}, and in each use
below the two terms are instances $p[x]$ and $p[y]$ of one term $p$,
which are related by \cref{lem:app-vcr}(4).  Part~6 is
\cref{lem:app-hstep}(2) and~(3).  Part~7 is \cref{lem:app-truN}.

\medskip
In the clause (V6) the completeness proof applies rule (I) to the
certificate and uses neither the semantic half of the clause nor
soundness; this is why completeness holds for every $L$.

\subsubsection{The induction over derivations}
\label{app:pf-ind}

A \emph{substitution} assigns a well-formed term to every variable
(\isn{sri\_host.sri\_ws}); the terms assigned may have free variables.  A
judgment $H \vdash c$ \emph{holds} (\isn{sri\_host.sri\_owsjt}) when for every
substitution $\sigma$: if $\models \sigma h$ for every $h \in H$,
then $\models \sigma c$.  The theorem is stated for an arbitrary
extra rule $X$ that satisfies one hypothesis, the \emph{soundness
obligation of $X$} (the locale \isn{sri\_sound}): whenever a step of
$X$ derives $H \vdash c$ from a valid proof list $P$, every judgment
of $P$ with a well-formed context holds, and $H$ is well-formed,
then $H \vdash c$ holds.

\medskip
\noindent\textbf{\Cref{thm:sound}, part~1}
(\isn{sri\_sound.sri\_prf\_sound}).
\vp{classical}
\emph{Let $T$ be a table over a valued order package and let the
extra rule satisfy its soundness obligation.  If $P$ is a valid proof
list of the host at $T$, $P$ contains $H \vdash c$ and $H$ is
well-formed, then $H \vdash c$ holds.}

\paragraph{Proof.}
Induction on the list $P$, for all $H$ and $c$.  A valid list is a
judgment added to a valid list $P'$, the judgment following by one
step from entries of $P'$.  The induction hypothesis is:
\begin{quote}
(IH) every judgment that $P'$ contains and whose context is
well-formed holds.
\end{quote}
A judgment of $P$ is in $P'$, where (IH) applies, or is the added
judgment, which follows from $P'$ by a step of one of four kinds
(\isn{sri\_host.sri\_dx\_split}): a rule of \rga read over the extended
language, rule (I), rule (E), or the extra rule.  The last kind is
the soundness obligation.

The induction hypothesis is a semantic statement.  Some cases below
(universal introduction, rule (I), the fixed-point rule; rule (E) for
the well-formedness of the slots) also use
that a premise is \emph{derivable}; this fact is not part of (IH)
and comes from the validity of $P'$: a judgment contained in a valid
proof list is derivable (\isn{kS.contains\_proves}), and its
conclusion is well-formed (\isn{sri\_host.sri\_valid\_wff}).

\paragraph{The rules of \rga{} (\isn{sri\_host0.sri\_dx\_step}).}
The case of each rule is \rga's soundness case for its
certificate-parametric evaluation~\cite{iga-paper}, with the facts
of \cref{lem:app-compl} in the places of their \rga{} counterparts.
In each case fix a substitution $\sigma$ that makes $H$ true.
\begin{itemize}
\item \emph{Structural rules} (hypothesis, weakening, cut, and
  substitution of a term for a variable).  For the first three,
  $\sigma$ makes the context of each premise true, by (IH) for the
  cut formula.  For the substitution rule the premise is read at the
  composition of the two substitutions.
\item \emph{Rules for equality, successor, negation and disjunction}
  (reflexivity and symmetry of equality, the rules that pass between
  a formula and its truth value, the introduction and elimination
  rules for disjunction and double negation, the successor rules).
  Each conclusion has its value by one of (V1), (V2) from the values
  that (IH) gives the premises, or by reading (V1), (V2) backward.
  An elimination rule with a discharged hypothesis applies (IH) to
  the premise whose extra hypothesis the first premise has made
  true.  A rule whose premises cannot both be true (a formula
  together with its negation; the bottom term being a number) holds
  because the uniqueness of values leaves no substitution to
  consider.  No certificate occurs.
\item \emph{Substitution of equals.}  From $a = b$ and $p[a]$ infer
  $p[b]$.  By (IH), $\sigma a$ and $\sigma b$ have the same number as
  value, and \cref{lem:app-compl}(5) moves the truth of $p$.
\item \emph{Conversion rules} (a head step forward or backward, also
  under an equation or a negation, and the recursor equation at a
  successor).  By \cref{lem:app-compl}(6), after noting that $\sigma$
  maps a head step to a head step.
\item \emph{Number induction at a formula of the extended language.}
  From $c[0]$, from $i\NN,\, c[i],\, H \vdash c[S\,i]$ and from
  $a\NN$ infer $c[a]$.  By (IH), $\sigma a$ has a number $m$ as
  value.  An induction on $j$ in HOL shows $\models (\sigma c)[\bar
  \jmath]$ for every $j$: the base is (IH) for the first premise, and
  the step is (IH) for the second premise at the substitution that
  agrees with $\sigma$ except that $i$ is mapped to
  $\bar\jmath$, which makes $i\NN$ and $c[i]$ true and, since $i$ is
  not free in $H$, makes $H$ true.  \Cref{lem:app-compl}(5) moves
  $\models (\sigma c)[\bar m]$ to $\models (\sigma c)[\sigma a]$.
\item \emph{Universal introduction.}  From
  $x\NN,\, H \vdash f \cdot x$ with $x$ fresh infer
  $H \vdash \cA \cdot f$.  The clause (V4) asks for a certificate and
  for witnesses.  For the certificate, the premise is derivable by
  the validity of $P'$; applying $\sigma$ to its derivation gives
  $x\NN,\, \sigma H \vdash (\sigma f) \cdot x$.  Each member of
  $\sigma H$ is true and well-formed, hence derivable from no
  hypothesis by \cref{lem:app-compl}(1), and is cut.  The result
  $x\NN \vdash (\sigma f) \cdot x$ is the certificate.  For the
  witness at $n$, apply (IH) to the premise at the substitution that
  agrees with $\sigma$ and maps $x$ to $\bar n$.
\item \emph{Universal elimination.}  From $\cA \cdot f$ and $a\NN$
  infer $f \cdot a$.  Reading (V4) backward gives the witness at the
  value $m$ of $\sigma a$, and \cref{lem:app-compl}(5) moves the
  truth from $(\sigma f) \cdot \bar m$ to
  $(\sigma f) \cdot (\sigma a)$.  The value $\fls$ of
  $\cA \cdot \sigma f$ is excluded by uniqueness.
\item \emph{Introduction of a negated universal.}  From
  $\neg(f \cdot a)$ and $a\NN$ infer $\neg(\cA \cdot f)$.  With $m$
  the value of $\sigma a$, \cref{lem:app-compl}(5) makes
  $(\sigma f) \cdot \bar m$ false.  The clause (V5) asks for a
  certificate of $\emptyset \vdash \neg((\sigma f) \cdot \bar m)$;
  the term is true and well-formed, and \cref{lem:app-compl}(1)
  supplies the derivation.
\item \emph{Elimination of a negated universal.}  From
  $\neg(\cA \cdot f)$ and
  $x\NN,\, \neg(f \cdot x),\, H \vdash c$ infer $c$.  Reading (V5)
  backward gives a number $i$ at which $(\sigma f) \cdot \bar\imath$
  is false, and (IH) applies to the second premise at the
  substitution that maps $x$ to $\bar\imath$.
\end{itemize}
The freshness conditions and the passage between $\sigma$ and its
variants at one variable are bookkeeping; in the mechanization the
eigenvariable is the de~Bruijn index $0$ and the context is lifted.

\medskip
The mechanized case analysis has $42$ cases, one for each rule of
\rga{} in the relation \isn{sri\_host.sri\_dx}.  The following table assigns
the case names (each with the prefix \isn{rkx\_}) to the nine groups
above.
\begin{center}
\small
\begin{tabular}{@{}p{0.31\linewidth}p{0.64\linewidth}@{}}
\hline
Group & Cases of \isn{sri\_host0.sri\_dx\_step} \\
\hline
Structural rules &
  \isn{hyp}, \isn{wk1}, \isn{cut}, \isn{sub1} \\
Equality, successor, negation, disjunction &
  \isn{true\_eqI}, \isn{true\_eqE}, \isn{false\_eqI},
  \isn{false\_eqE}, \isn{negE}, \isn{dnegI}, \isn{dnegE},
  \isn{disjI1}, \isn{disjI2}, \isn{disjI3}, \isn{disjE1},
  \isn{disjE2}, \isn{disjE3}, \isn{eq\_refl1}, \isn{eq\_refl2},
  \isn{eq\_sym}, \isn{ne\_sym}, \isn{eqTI}, \isn{eqTE}, \isn{0},
  \isn{suc\_ne0}, \isn{suc\_neI}, \isn{suc\_TI}, \isn{suc\_eqE},
  \isn{suc\_neE}, \isn{suc\_TE}, \isn{bot\_TE} \\
Substitution of equals & \isn{eq\_subs} \\
Conversion rules &
  \isn{conv}, \isn{convE}, \isn{conv\_eq}, \isn{conv\_negE},
  \isn{R\_suc} \\
Number induction & \isn{nat\_ind} \\
Universal introduction & \isn{allI} \\
Universal elimination & \isn{allE} \\
Introduction of a negated universal & \isn{not\_allI} \\
Elimination of a negated universal & \isn{not\_allE} \\
\hline
\end{tabular}
\end{center}

\paragraph{Rule (I) (\isn{sri\_host0.sri\_I\_sound},
\isn{sri\_host0.sri\_I\_step}).}
The step derives $\Gamma \vdash \ri{\kc k}{\vec t}{b}$ from the slot
premises $\Gamma \vdash t_i\NN$ and the premise
$\ante(\kc k, \vec t\,),\, \Gamma \vdash b$, with $\kc k \in E$ and
$n = \ar(\kc k)$ slots.  The following facts are available.
\begin{itemize}
\item[(a)] Each slot premise is derivable and holds; the third
  premise is derivable and holds.  Derivability is the validity of
  $P'$, and holding is (IH); the context
  $\ante(\kc k, \vec t\,), \Gamma$ is well-formed because the slots
  are well-formed (from the derivability of $t_i\NN$) and antecedents
  at well-formed slots are well-formed (a bookkeeping condition).
\end{itemize}
Let $\sigma$ make $\Gamma$ true.  The three premises of the clause
(V6) for $\sigma(\ri{\kc k}{\vec t}{b}) =
\ri{\kc k}{\sigma\vec t}{\sigma b}$ are established in turn.
\begin{enumerate}
\item \emph{Slot values.}  Since the slot premises hold,
  $\models \sigma t_i\NN$, so each $\sigma t_i$ has a number $n_i$ as
  value (\cref{lem:app-compl}(7)).  This step is the first use of
  the slot premises.  Let $A = \ante(\kc k, \vec{\bar n})$.
\item \emph{The certificate $A \vdash \sigma b$.}  Apply $\sigma$ to
  the derivation of the third premise:
  $\sigma(\ante(\kc k, \vec t\,)),\, \sigma\Gamma \vdash \sigma b$.
  Antecedents commute with substitution, so the first hypothesis is
  $\ante(\kc k, \sigma\vec t\,)$.  Each member of $\sigma\Gamma$ is
  true and well-formed, hence derivable from no hypothesis by
  \cref{lem:app-compl}(1), and is cut:
  \[
     \ante(\kc k, \sigma\vec t\,) \vdash \sigma b .
  \]
  By \cref{lem:app-compl}(2),
  $\emptyset \vdash \sigma t_i = \bar n_i$ for each $i$; by symmetry
  and weakening, $A \vdash \bar n_i = \sigma t_i$.  From the
  hypothesis $A$, \cref{lem:app-compl}(4) gives
  $A \vdash \ante(\kc k, \sigma\vec t\,)$.  A cut gives
  $A \vdash \sigma b$.  \cref{lem:app-compl}(2), which this step applies to the slots, and
\cref{lem:app-compl}(3), which step~3 applies, ask that the slots be
well-formed; the well-formedness comes from the slot premises, and is
their second use.
\item \emph{The semantic half.}  Assume $\Lev(\lv(\kc k), A)$.  By
  level-up (\cref{cor:app-up}), $\models A$.  By
  \cref{lem:app-compl}(3), $\models \ante(\kc k, \sigma\vec t\,)$,
  which is $\models \sigma(\ante(\kc k, \vec t\,))$.  So $\sigma$
  makes the context $\ante(\kc k, \vec t\,), \Gamma$ true, and since
  the third premise holds, $\models \sigma b$.
\end{enumerate}
The clause (V6), with the head of
$\kc k \cdot \sigma t_1 \cdots \sigma t_n$ collected by (H5)
(\isn{sri\_host.sri\_clause\_I}), gives
$\models \ri{\kc k}{\sigma\vec t}{\sigma b}$.

The case of rule (I) uses of the table only the bookkeeping
conditions, and uses no property of the order package: the case is
proved for every host at the empty bound list.  In particular the
guard condition, the accessibility condition and the value fact are
not used in this case, and level-up, not level-down, is the fact
about the level evaluation that the case uses.

\paragraph{Rule (E) (\isn{sri\_hostv0.sri\_E\_sound},
\isn{sri\_hostv0.sri\_E\_step}).}
The step derives $\Gamma \vdash b$ from
$\Gamma \vdash \ri{\kc k}{\vec t}{b}$ and
$\Gamma \vdash \ante(\kc k, \vec t\,)$.  Both premises hold by (IH).
Let $\sigma$ make $\Gamma$ true.
\begin{enumerate}
\item $\models \ri{\kc k}{\sigma\vec t}{\sigma b}$, by the first
  premise.
\item Reading (V6) backward (\isn{sri\_host.sri\_clause\_E}): there are numbers
  $\vec n$ such that each $\sigma t_i$ has the value $n_i$, and
  \[
    \Lev\bigl(\lv(\kc k), \ante(\kc k, \vec{\bar n})\bigr)
    \quad\text{implies}\quad \models \sigma b .
  \]
  The certificate that the clause also provides is not used.
\item $\models \ante(\kc k, \sigma\vec t\,)$, by the second premise
  and because antecedents commute with substitution.
\item $\models \ante(\kc k, \vec{\bar n})$, by \cref{lem:app-compl}(3); the
  slots $\sigma t_i$ are well-formed, as that part asks, because the
  first premise is derivable by the validity of $P'$ and so has a
  well-formed conclusion (\isn{sri\_host.sri\_valid\_wff}).
\item $\Lev(\lv(\kc k), \ante(\kc k, \vec{\bar n}))$, by level-down
  (\cref{lem:lvldown}).
\item $\models \sigma b$, by 2 and 5.
\end{enumerate}
Step~5 is the single place in the proof of \cref{thm:sound} where
the guard condition, the accessibility condition and the valued
package are used, each inside the proof of \cref{lem:lvldown} at the
places listed after that proof.  The slot premises of rule (I) are
not premises of rule (E); the slot values in step~2 come from the
truth of the rule-implication.

\paragraph{The language guard.}
Rules (I) and (E) have the side condition that the rule-implication
is well-formed in the extended language.  The two cases above do not
use the side condition: the well-formedness facts that they use come
from the validity of the proof list.

\subsubsection{The fixed-point rule}
\label{app:pf-fix}

The host of the main text has the fixed-point rule as its extra rule
(\isn{sri\_tab.sgf\_gfix}).  In the notation of~\eqref{eq:gfix}: from
\[
  \Gamma \vdash (\fix\,\Phi) \cdot x, \qquad
  \Gamma \vdash x\NN, \qquad
  i\NN,\ \Phi[c](i),\ \Gamma \vdash c(i)
\]
infer $\Gamma \vdash c(x)$, where $\Phi$ is positive in the full
grammar of \S\ref{sec:gfix}, $\Phi$ and $c$ are well-formed and $i$
is not free in $\Gamma$, $c$ or $\Phi$.  The third premise is the
\emph{step premise}.  Soundness of the host with this rule
(\isn{rga.sgf\_sound}) is the theorem of \S\ref{app:pf-ind} together
with the following proposition, which holds at every table and uses
no property of the order package.

\begin{prop}[The soundness obligation of the fixed-point rule;
\isn{sgf\_host0.sgf\_X\_sound}]
\label{prop:app-fix}
\vp{classical}
At every table, if a step of the fixed-point rule derives
$H \vdash c(x)$ from a valid proof list $P$, every judgment of $P$
with a well-formed context holds, and $H$ is well-formed, then
$H \vdash c(x)$ holds.
\end{prop}

The proof follows \iga's proof for its certificate
evaluation~\cite{iga-paper}, with one new case.  The proof rests on
two lemmas.

\begin{lem}[The provable inclusion; \isn{sgf\_host0.sgf\_rep}]
\label{lem:app-rep}
\vp{classical; an admissible rule of the host}
Let the step premise $i\NN,\ \Phi[c](i),\ H \vdash c(i)$ be
derivable, with $\Phi$ positive and the side conditions of the rule,
let $H$ be well-formed, and let $\tau$ be a substitution such that
$\emptyset \vdash \tau h$ for every $h \in H$.  Write $\Phi_\tau$ and
$c_\tau$ for the images of $\Phi$ and $c$ under $\tau$ (the bound
variables of $\Phi$ and $c$ are not substituted).  Then for every
well-formed context $\Delta$ and well-formed term $v$,
\[
  \Delta \vdash v\NN
  \ \text{ and }\
  \Delta \vdash (\fix\,\Phi_\tau) \cdot v
  \quad\text{imply}\quad
  \Delta \vdash (\lambda z.\,c_\tau(z)) \cdot v .
\]
\end{lem}

\paragraph{Proof.}
The derivation applies the fixed-point rule to its own step premise.
Choose a variable $j$ not free in $\Delta$, $c_\tau$ or $\Phi_\tau$.
Apply to the derivation of the step premise the substitution that
agrees with $\tau$ and maps $i$ to $j$; since $i$ is not free in
$H$, $c$ or $\Phi$, the result is
$j\NN,\ \Phi_\tau[c_\tau](j),\ \tau H \vdash c_\tau(j)$.  The members
of $\tau H$ are derivable from no hypothesis and are cut, and
weakening gives
$j\NN,\ \Phi_\tau[c_\tau](j),\ \Delta \vdash c_\tau(j)$.  The body
$\Phi_\tau$ is positive, because positivity is preserved by
substitution outside the bound variables
(\isn{sri\_tab.sgf\_pos\_subf2}).  The fixed-point rule in the context
$\Delta$, with this step premise and the two hypotheses on $v$, gives
$\Delta \vdash c_\tau(v)$, and one conversion step gives the
conclusion.

\begin{lem}[Ground induction for the evaluation; \isn{sri\_host0.sgf\_gind},
by \isn{sri\_host0.sgf\_transport}]
\label{lem:app-gind}
\vp{classical}
Let $\Phi$ be positive and well-formed and $Q$ a well-formed term.
Assume:
\begin{enumerate}
\item[(rep)] for every well-formed $\Delta$ and $v$: if
  $\Delta \vdash v\NN$ and $\Delta \vdash (\fix\,\Phi) \cdot v$, then
  $\Delta \vdash Q \cdot v$; and the same with $\fix\,\Phi$ and $Q$
  lifted over one further bound variable;
\item[(clo)] for every number $n$: if $\models \Phi[Q](\bar n)$,
  then $\models Q \cdot \bar n$.
\end{enumerate}
Then $\models (\fix\,\Phi) \cdot \bar n$ implies
$\models Q \cdot \bar n$, for every number $n$.
\end{lem}

\paragraph{Proof.}
Write $T = \fix\,\Phi$.  The proof is a rule induction on the
evaluation of the host at the level evaluation and all constants,
with an invariant that speaks of all instances of positive and
negative formulas at once (\isn{sri\_host0.sgf\_transport}).

\emph{The grammar and the environments.}  The positivity grammar
(\isn{sri\_tab.sgf\_pos}, \isn{sri\_tab.sgf\_neg}; \S\ref{sec:gfix}) is stated for a
formula $\Psi$ and a number $k$ that splits the variables of $\Psi$
into three kinds: the \emph{recursion variable} $X$ (in the
mechanization the de~Bruijn index $k$), the \emph{number variables}
(the indices below $k$: the point of the fixed point and the
variables bound by the universal quantifiers above $\Psi$), and the
remaining variables, the parameters.  A \emph{slot term}
(\isn{rga.sgf\_slot}) is built from number variables, $0$ and $S$.  An
\emph{environment for $\Psi$} (\isn{sri\_host0.sgf\_env}~$T$~$k$) is a
substitution $\sigma$ such that
\[
  \sigma(X) = T, \qquad
  \sigma(v) \text{ is a numeral for every number variable } v, \qquad
  \sigma(j) \text{ is well-formed for every variable } j .
\]
For an environment $\sigma$ write $\Psi_\sigma[T]$ for $\sigma\Psi$
and $\Psi_\sigma[Q]$ for the image of $\Psi$ under the substitution
that maps $X$ to $Q$ and agrees with $\sigma$ elsewhere.  For a
formula $d$ with one more number variable $y$, write
$\lambda y.\,d_\sigma[T]$ and $\lambda y.\,d_\sigma[Q]$ for the
$\lambda$-terms whose bodies are the corresponding images of $d$
with $y$ left bound.

\emph{The invariant.}  For a term $t$ and a value $v$, the invariant
$\mathrm{Inv}(t, v)$ (\isn{sri\_host0.sgfInv}) is the conjunction of five
statements (\isn{sri\_host0.sgfA}, \isn{sri\_host0.sgfPP}, \isn{sri\_host0.sgfNP}, \isn{sri\_host0.sgfRPP},
\isn{sri\_host0.sgfRNP}):
\begin{align*}
\text{(A)}\quad
 & \text{for every } m:\ \text{if } t = T \cdot \bar m
   \text{ and } v = \tru, \text{ then } \models Q \cdot \bar m; \\
\text{(P)}\quad
 & \text{for every positive } \Psi \text{ and environment } \sigma:\
   \text{if } t = \Psi_\sigma[T] \text{ and } v = \tru,
   \text{ then } \models \Psi_\sigma[Q]; \\
\text{(N)}\quad
 & \text{for every negative } \Psi \text{ and environment } \sigma:\
   \text{if } t = \Psi_\sigma[T] \text{ and } v = \fls,
   \text{ then } \Psi_\sigma[Q] \text{ has the value } \fls; \\
\text{(RP)}\quad
 & \text{for every } d \text{ positive with the further number
   variable } y, \text{ environment } \sigma \text{ and } m: \\
 & \quad \text{if } t = (\lambda y.\,d_\sigma[T]) \cdot \bar m
   \text{ and } v = \tru, \text{ then }
   \models (\lambda y.\,d_\sigma[Q]) \cdot \bar m; \\
\text{(RN)}\quad
 & \text{the same for negative } d \text{ and the value } \fls .
\end{align*}
The claim proved by the induction is: if $t$ has the value $v$, then
$\mathrm{Inv}(t, v)$; for head judgments nothing is claimed.  The
lemma is the conjunct (A) at the judgment
$\models T \cdot \bar n$.  The conjuncts (RP) and (RN) exist for
the universal quantifier, whose witnesses are the terms
$u \cdot \bar n$ with $u$ a $\lambda$-term.  In each clause the
conjuncts are proved by analyzing how the term of the clause can be
an instance $\Psi_\sigma[T]$, by the grammar clause of $\Psi$
(\isn{sri\_tab.sgf\_pos\_substE}, \isn{sri\_tab.sgf\_neg\_substE}); a conjunct whose
hypothesis no term of the clause's form satisfies holds trivially.
If $X$ does not occur in $\Psi$, the two instances are the same term
and the judgment at hand is the conclusion.

\emph{The $\beta$-clause (V3).}  The term is $t_0 \cdot u$, where
$t_0$ has the head $\lambda b$ and $b[u]$ has the value $v$, with
the induction hypothesis $\mathrm{Inv}(b[u], v)$.
\begin{itemize}
\item (A): let $t_0 \cdot u = T \cdot \bar m$ and $v = \tru$.  The
  term $T$ has the head $\lambda z.\,\Phi[T](z)$ and no other
  (\isn{sri\_host0.sgf\_rkh\_Gfix\_inv}), so $b[u]$ is $\Phi[T](\bar m)$, the
  instance of the body $\Phi$ under the environment that maps the
  point to $\bar m$ and $X$ to $T$ (\isn{sri\_host0.sgf\_env\_start}).  The
  conjunct (P) of the induction hypothesis at the positive formula
  $\Phi$ gives $\models \Phi[Q](\bar m)$, and (clo) gives
  $\models Q \cdot \bar m$.
\item (P) at an atom $\Psi = X \cdot s$ with a slot term $s$: the
  environment sends $s$ to a numeral $\bar m$
  (\isn{sri\_host0.sgf\_env\_atom}), so the term is $T \cdot \bar m$, and (A),
  just proved, gives $\models Q \cdot \bar m$, which is
  $\models \Psi_\sigma[Q]$.  The other grammar clauses do not
  produce a term whose function part has a $\lambda$-head.
\item (RP), (RN): let
  $t_0 \cdot u = (\lambda y.\,d_\sigma[T]) \cdot \bar m$.  Then
  $b[u]$ is the instance of $d$ under the environment that extends
  $\sigma$ by $y \mapsto \bar m$ (\isn{sri\_host0.sgf\_env\_bind}); the
  conjunct (P), respectively (N), of the induction hypothesis gives
  the value of the instance with $Q$, and the clause (V3) gives the
  value of $(\lambda y.\,d_\sigma[Q]) \cdot \bar m$.
\end{itemize}

\emph{The clauses of \iga's grammar without a certificate.}  The
cases of (V1), (V2) and of the recursor clauses (disjunction,
negation, and terms of no form that the grammar reads) are those of
\iga's proof~\cite{iga-paper}: a positive disjunction with a true
disjunct uses (P) at that disjunct, a negation passes between (P) and (N), a false disjunction uses (N) at both disjuncts, and $0$, $S\,a$, an equation and a recursor term are no instance of a formula of the grammar that contains $X$ (\isn{sri\_host0.sgf\_noshape} for the first three, \isn{sri\_host0.sgf\_otherhead} for the recursor).
These cases are not transcribed.

\emph{The universal cases, stated precisely.}  The clause (V4): the
term is $t_0 \cdot u$, $t_0$ has the head $\cA$, a certificate
$x\NN \vdash u \cdot x$ is given, and for every $n$ the witness
$u \cdot \bar n$ is true with the induction hypothesis
$\mathrm{Inv}(u \cdot \bar n, \tru)$.  The only conjunct with a
satisfiable hypothesis and $X$ in $\Psi$ is (P) at
$\Psi = \forall y.\,d$ with $d$ positive, where $t_0 = \cA$ and
$u = \lambda y.\,d_\sigma[T]$.  Put $u' = \lambda y.\,d_\sigma[Q]$;
the clause (V4) for $\cA \cdot u'$ asks for a certificate and for
witnesses.
\begin{itemize}
\item \emph{The certificate} (\isn{sri\_host0.sgf\_cert\_allT}).  One
  conversion step turns the given certificate into
  $x\NN \vdash d_{\sigma'}[T]$, where $\sigma'$ extends $\sigma$ by
  $y \mapsto x$ and its images are lifted to make room for $x$.  In
  the context $x\NN$ every number variable of $d$ is sent to a term
  that is derivably a number: $x$ by the hypothesis, the others
  being numerals.  Positive replacement at the level of derivations
  (\isn{sri\_host0.sgf\_posrep\_env}, first part; step (ii) of the new case
  below) turns this derivation into $x\NN \vdash d_{\sigma'}[Q]$.
  It uses the hypothesis (rep) in its \emph{lifted} form, because
  $T$ and $Q$ occur lifted under the variable $x$.  One conversion
  step back gives the certificate $x\NN \vdash u' \cdot x$.
\item \emph{The witnesses.}  For every $n$, the conjunct (RP) of
  $\mathrm{Inv}(u \cdot \bar n, \tru)$ at $d$, $\sigma$ and $n$
  gives $\models u' \cdot \bar n$.
\end{itemize}
The clause (V5): the term is $t_0 \cdot u$ with the head $\cA$, a
certificate $\emptyset \vdash \neg(u \cdot \bar\imath)$, and the
witness $u \cdot \bar\imath$ with the value $\fls$ and its induction
hypothesis.  The conjunct concerned is (N) at $\Psi = \forall y.\,d$
with $d$ negative.  For the certificate (\isn{sri\_host0.sgf\_cert\_allF}), a
conversion step under the negation gives
$\emptyset \vdash \neg d_{\sigma''}[T]$, where $\sigma''$ extends
$\sigma$ by $y \mapsto \bar\imath$ and is an environment for $d$;
the second part of \isn{sri\_host0.sgf\_posrep\_env}, the form for a negated
negative formula, gives $\emptyset \vdash \neg d_{\sigma''}[Q]$,
using (rep) itself, with no lifting because no variable is bound;
and a conversion step back gives
$\emptyset \vdash \neg(u' \cdot \bar\imath)$.  The witness is the
conjunct (RN) of the induction hypothesis.

\emph{The new case: a positive rule-implication
(\isn{sri\_host0.sgf\_ri\_node}).}  This is the clause (V6) and the conjunct (P).
Let $\Psi = \ri{\kc k}{\vec s}{b}$ with $b$
positive and every $s_i$ a slot term, and let the instance of $\Psi$
with $\fix\,\Phi$ be true by (V6), with slot values $\vec n$, a
certificate $A \vdash b_{\fix}$ for $A = \ante(\kc k, \vec{\bar n})$,
and the semantic half ``$\Lev(\lv(\kc k), A)$ implies
$\models b_{\fix}$'', where $b_{\fix}$ and $b_Q$ are the instances of
$b$ with $\fix\,\Phi$ and with $Q$.  The three premises of (V6) for
the instance with $Q$ are obtained as follows.  (i) A slot term does
not contain the recursion variable (\isn{sri\_tab.sgf\_slots\_upd}), and the
environment sends the variables of a slot term to numerals, so the
slots of the two instances are the same terms, with the same head
and the same values $\vec n$; hence the antecedent instance $A$ and
the hypothesis of the semantic half are the same.  This step is
where the grammar clause's condition on the slots is used.
(ii) The certificate $A \vdash b_Q$ is obtained from
$A \vdash b_{\fix}$ by positive replacement at the level of
derivations (\isn{sri\_host0.sgf\_posrep\_env}): by induction on the positivity
of $b$, a derivation of the instance with $\fix\,\Phi$ in a context
is turned into a derivation of the instance with $Q$, using (rep) at
the atoms; at a nested rule-implication the replacement applies rule
(E), replaces in the consequent, and applies rule (I) again
(\isn{sri\_host0.sgf\_posrep\_ri}).  (iii) Under the hypothesis
$\Lev(\lv(\kc k), A)$ the semantic half gives $\models b_{\fix}$
together with the induction hypothesis for that judgment, and the
induction hypothesis at the positive formula $b$ gives
$\models b_Q$.

\paragraph{Proof of \cref{prop:app-fix}.}
Let the step derive $H \vdash c(x)$ from the three premises, and let
$\sigma$ make $H$ true.  Write $\Phi_\sigma$, $c_\sigma$ for the
images under $\sigma$ and $Q = \lambda z.\,c_\sigma(z)$.
\begin{enumerate}
\item By the hypothesis on $P$ at the premise $H \vdash x\NN$, the
  term $\sigma x$ has a number $a$ as value.
\item By the hypothesis on $P$ at the premise
  $H \vdash (\fix\,\Phi) \cdot x$,
  $\models (\fix\,\Phi_\sigma) \cdot \sigma x$, and by
  \cref{lem:app-compl}(5),
  $\models (\fix\,\Phi_\sigma) \cdot \bar a$.
\item Each $\sigma h$, $h \in H$, is true and well-formed, hence
  derivable from no hypothesis by \cref{lem:app-compl}(1).
\item The step premise is derivable by the validity of $P$.  With 3,
  \cref{lem:app-rep} at $\tau = \sigma$ gives the hypothesis (rep) of
  \cref{lem:app-gind} for $\Phi_\sigma$ and $Q$; the lifted form is \cref{lem:app-rep} at the lifted substitution, whose
hypothesis holds because a derivation from no hypothesis stays one when
its free variables are shifted.
\item The hypothesis (clo): let $\models \Phi_\sigma[Q](\bar n)$.
  The substitution that agrees with $\sigma$ and maps $i$ to
  $\bar n$ makes $i\NN$ true, makes $\Phi[c](i)$ true by the
  assumption, and makes $H$ true because $i$ is not free in $H$.
  The step premise holds, so $\models c_\sigma(\bar n)$, and the clause (V3) gives $\models Q \cdot \bar n$.
\item \Cref{lem:app-gind} gives $\models Q \cdot \bar a$.
\item By \cref{lem:app-compl}(5), $\models Q \cdot \sigma x$, and by
  \cref{lem:app-compl}(6), $\models c_\sigma(\sigma x)$, which is
  $\models \sigma(c(x))$.
\end{enumerate}
The identities between $\sigma$ applied to a term with bound
variables and the images $\Phi_\sigma$, $c_\sigma$ are bookkeeping
with de~Bruijn lifting.

\subsubsection{Parts~2 and~3, and the bound list}
\label{app:pf-cons}

\noindent\textbf{\Cref{thm:sound}, parts~2 and~3}
(\isn{sri\_sound.sri\_true\_iff}, \isn{sri\_sound.sri\_consistent}; at the fixed-point rule
\isn{sgf\_hostv.sgf\_true\_iff}, \isn{sgf\_hostv.sgf\_consistent}).
\vp{classical}
\emph{Let $T$ be a table over a valued order package.  For every
well-formed $c$, $\emptyset \hst{T} c$ iff $\models c$; and
$\emptyset \nhst{T} 0 = 1$.}

\paragraph{Proof.}
If $\emptyset \vdash c$, part~1 at the empty context and the
identity substitution gives $\models c$ (\isn{sri\_sound.sri\_provable\_true});
the empty context is well-formed and constrains no substitution.  The converse is \cref{lem:app-compl}(1) at $L = \Lev$ and
$K = E$.  For part~3, if $0 = 1$ were derivable, $0 = S\,0$ would
have the value $\tru$; reading (V1) backward, $0$ and $S\,0$ would
have the same number as value, but their values are $0$ and $1$ by
\cref{lem:app-basic}(3).  For the host of the main text the extra
rule satisfies its soundness obligation by \cref{prop:app-fix}.

\paragraph{The bound list.}
A step of the host at a bound list is a step of the host at the
empty bound list, because the bound list adds premises to rule (I)
and changes nothing else (\isn{sri\_host.sri\_derives\_sub0}).  A derivation
at any bound list is therefore a derivation at the empty one, and
part~3 holds at every bound list (\isn{sri\_sound.sri\_consistent\_at},
\isn{sgf\_hostv.sgf\_consistent\_at}); this is the extension that
\cref{rem:bound} states.

\subsubsection{What is not shown}
\label{app:pf-sound-not}

\begin{itemize}
\item The cases of the rules of \rga in the induction over
  derivations are given by groups of rules, each with its reason.
  The argument of a single rule is that of \rga's soundness proof
  for its certificate-parametric evaluation~\cite{iga-paper} and is
  not transcribed.
\item In the proof for the fixed-point rule, the clauses of \iga's
  grammar without a certificate are those of \iga's
  proof~\cite{iga-paper} and are not transcribed.
\item The bookkeeping named at the head of this appendix is
  compressed throughout, and the text says so where it occurs.
\item The facts about the evaluation that are collected in
  \cref{lem:app-compl} are quoted in this section and proved in
  \S\ref{app:pf-complete}.
\item The section proves soundness under the hypotheses of
  \cref{thm:sound} and shows nothing about data that fail one of
  them; the controls of \S\ref{app:pf-ctl} treat such data.
\end{itemize}

\providecommand{\can}[1]{\lceil #1 \rceil}              %
\providecommand{\vcr}[1]{\approx_{#1}}                  %
\providecommand{\vcs}[1]{\approx^{1}_{#1}}              %

\subsection{Completeness and the value congruence}
\label{app:pf-complete}

This section proves \cref{thm:complete}, the facts about the
evaluation that the soundness proof of \S\ref{app:pf-sound} quotes as
\cref{lem:app-compl}, and \cref{cor:props}.  The section stands after
the soundness section because the main text states completeness after
soundness; in the order of proof it comes first.  Of
\S\ref{app:pf-sound} the proofs of
\S\S\ref{app:pf-cmp-rules}--\ref{app:pf-hstep} use the definition of
the evaluation (\cref{def:app-eval}) and its basic facts
(\cref{lem:app-basic}) and nothing else, so that no fact is used
before it is proved.  Only \S\ref{app:pf-props} uses soundness.

Everything in \S\S\ref{app:pf-cmp-rules}--\ref{app:pf-hstep} holds at
every table, and the bookkeeping conditions are the only table
conditions used: the package is not assumed to be valued, and the
guard condition and the accessibility condition play no part.  The
statements hold for every relation $L$ and every set $K$ of admitted
constants, and for every extra rule $X$.  The bound list is empty
(the locale \isn{sri\_host0}), because the proof applies rule (I)
without bound premises.  The parameters $L, K$ are fixed and omitted
from the judgments; a step index is written only where a step depends
on it.

\paragraph{Truth values as numbers.}
\Cref{def:app-eval} takes the truth values $\tru$ and $\fls$ to be
the numbers $1$ and $0$, as the mechanization does; \rga{} reads a
term as a formula by comparing it with the numeral $\bar 1$.  For a
value $v$ the numeral $\bar v$ is therefore $\bar 1$ for $\tru$ and
$\bar 0$ for $\fls$, and $\models c$ holds for every term $c$ with
the value $1$, for instance $S\,0$.

\paragraph{Spines.}
For a term $t$ and a list $\vec u = u_1, \ldots, u_n$ of terms,
$t\,\vec u$ is the iterated application
$t \cdot u_1 \cdots u_n$ (\isn{rga\_syntax.app\_spine}); the list may be empty.
The \emph{canonical term} $\can w$ of a head $w$ (\isn{sri\_tab.kd\_canon}) is
the head read as a term: $\can{\lambda b} = \lambda b$,
$\can{\mathsf R} = \mathsf R$,
$\can{\mathsf R\,g} = \mathsf R \cdot g$,
$\can{\mathsf R\,g\,h} = \mathsf R \cdot g \cdot h$,
$\can{\cA} = \cA$, and
$\can{\hds{\kc k}{\vec t\,}} = \kc k\,\vec t$.

\subsubsection{The rules of the host that the proof uses}
\label{app:pf-cmp-rules}

The host has every rule of \rga{} over the extended language.  The
completeness proof uses the following rules and derived rules.
\vp{classical; admissible rules of the host}Each passes from
derivable judgments of the host to a derivable judgment, in every
context $\Gamma$, with the terms well-formed; three clauses are
judgments and not rules: reflexivity at $0$ in (Eq), the first
clause of (Ne) for each pair of distinct numbers, and the last
clause of (Q) for each number.
\begin{itemize}
\item[(T)] $\Gamma \vdash c$ iff
  $\Gamma \vdash c = \bar 1$ (\isn{ir\_true\_eqI},
  \isn{ir\_true\_eqE}).
\item[(F)] $\Gamma \vdash \neg c$ iff
  $\Gamma \vdash c = \bar 0$ (\isn{ir\_false\_eqI},
  \isn{ir\_false\_eqE}).
\item[(Eq)] Equality is reflexive at $0$,
  symmetric and transitive; from $a = b$ infer $S\,a = S\,b$
  (\isn{ir\_suc\_eqI}); from $a = b$ infer $a\NN$
  (\isn{ir\_eqD\_N1}); and from $a = b$ and $p[a]$ infer $p[b]$, the
  substitution of equals (\isn{ir\_eq\_subs}).
\item[(Ne)] For numbers $j \ne k$,
  $\Gamma \vdash \bar\jmath \ne \bar k$ (\isn{sri\_host.sri\_num\_ne}, by
  induction on $j$ from the successor rules); hence from
  $a = \bar\jmath$ and $b = \bar k$ with $j \ne k$ infer $a \ne b$,
  by two substitutions of equals (\isn{sri\_host.sri\_ne\_transport}).
\item[(Cv)] If $c$ reduces to $c'$ by one
  head step and $\Gamma \vdash c'\NN$, then $\Gamma \vdash c = c'$
  (\isn{ir\_conv\_eq}).  With (Eq): if $c$ reduces to $c'$ by one
  head step and $\Gamma \vdash c' = \bar m$, then
  $\Gamma \vdash c = \bar m$.
\item[(Lg)] From $a$ infer $\neg\neg a$
  (\isn{ir\_dnegI}); from $a$ infer $a \vee b$ and from $b$ infer
  $a \vee b$; from $\neg a$ and $\neg b$ infer $\neg(a \vee b)$
  (\isn{ir\_disjI3}).
\item[(Q)] Universal introduction: from
  $x\NN \vdash u \cdot x$ with $x$ not free in $u$ infer
  $\emptyset \vdash \cA \cdot u$ (\isn{ir\_allI}); introduction of a
  negated universal: from $\neg(u \cdot a)$ and $a\NN$ infer
  $\neg(\cA \cdot u)$ (\isn{ir\_not\_allI}); and
  $\Gamma \vdash \bar n\NN$ for every number $n$ (\isn{ir\_num\_N}).
\item[(I)] Rule (I) at the empty bound
  list (\isn{sri\_host0.sri\_ir\_I}): for $\kc k \in E$ and
  $\ar(\kc k)$ slots $\vec t$, from $\Gamma \vdash t_i\NN$ for every
  $i$ and $\ante(\kc k, \vec t\,), \Gamma \vdash b$ infer
  $\Gamma \vdash \ri{\kc k}{\vec t}{b}$.
\end{itemize}
A derivable formula is well-formed (\isn{sri\_host.sri\_ent\_wff}); the proofs
use this fact to obtain the well-formedness of the two sides of a
derivable equation.

The head step of the extended language (\isn{rga\_syntax.hstepx}~$E$) is the
least relation with the following four clauses, which are those of
\rga's head step with well-formedness read in the extended language:
$(\lambda b) \cdot t$ reduces to $b[t]$ for well-formed $t$;
$\mathsf R \cdot g \cdot h \cdot 0$ reduces to $g$ for well-formed
$h$;
$\mathsf R \cdot g \cdot h \cdot S\,\bar n$ reduces to
$h \cdot \bar n \cdot (\mathsf R \cdot g \cdot h \cdot \bar n)$ for
well-formed $g$; and if $t$ reduces to $t'$ then $t \cdot u$ reduces
to $t' \cdot u$.  By the last clause, if $t$ reduces to $t'$ then
$t\,\vec u$ reduces to $t'\,\vec u$ for every list $\vec u$
(\isn{sri\_host.hstepx\_spine}).  No clause mentions a constant of $E$: the
extended language has no new reduction.

\begin{lem}[Two transports along equations; \isn{sri\_host.sri\_ante\_eq},
\isn{sri\_host.sri\_eq\_spine\_R3}]
\label{lem:app-eqtr}
\vp{classical; admissible rules of the host}
\begin{enumerate}
\item \emph{Equal slots.}  Let $\kc k \in E$ and let $\vec s$,
  $\vec t$ be lists of $\ar(\kc k)$ terms.  If
  $\Gamma \vdash s_i = t_i$ for every $i$ and
  $\Gamma \vdash \ante(\kc k, \vec s\,)$, then
  $\Gamma \vdash \ante(\kc k, \vec t\,)$.  This part holds at every
  bound list.
\item \emph{The scrutinee of the recursor.}  Let $g$, $h$ and the
  members of $\vec u$ be well-formed.  If $\emptyset \vdash m = x$ and
  $\emptyset \vdash
     (\mathsf R \cdot g \cdot h \cdot x)\,\vec u = \bar r$,
  then
  $\emptyset \vdash
     (\mathsf R \cdot g \cdot h \cdot m)\,\vec u = \bar r$.
\end{enumerate}
\end{lem}

\paragraph{Proof.}
Part~1 replaces one slot at a time, from left to right
(\isn{sri\_host.sri\_ante\_eq\_gen}, by induction on the list of equations with
the slots already replaced as a prefix).  For one slot
(\isn{sri\_host.sri\_ante\_eq1}): let the slots be $\vec p, s, \vec q$ and let
$\Gamma \vdash s = t$.  Choose a variable $v$ that is free in no
member of $\vec p, \vec q$.  The term
$p = \ante(\kc k, (\vec p, v, \vec q\,))$ is well-formed by the
bookkeeping condition on well-formedness, and for every term $x$ the
substitution of $x$ for $v$ in $p$ is
$\ante(\kc k, (\vec p, x, \vec q\,))$, because antecedents commute
with substitution (the bookkeeping condition) and the substitution
leaves $\vec p$ and $\vec q$ unchanged.  The substitution of equals
at $p$ and $v$ turns $\Gamma \vdash \ante(\kc k, (\vec p, s, \vec q\,))$
into $\Gamma \vdash \ante(\kc k, (\vec p, t, \vec q\,))$.  The
well-formedness of the slots comes from the derivable equations.
Part~2 is one substitution of equals, at the term
$(\mathsf R \cdot g \cdot h \cdot v)\,\vec u = \bar r$ with a
variable $v$ that is free in none of $g$, $h$, $\vec u$, after the
equation $m = x$ is turned around by symmetry.  The choice of a fresh
variable is the one piece of bookkeeping that open terms add.

\subsubsection{Completeness}
\label{app:pf-cmp}

The value judgment and the head judgment are defined together, and
the induction carries a statement for heads as well.  A head is not a value, so the
statement for a head $w$ of $t$ says that $t$ may stand for $\can w$
in front of any further arguments.

\begin{defi}[Head transfer; \isn{sri\_host.sri\_hok}]
\label{def:app-hok}
A term $t$ \emph{transfers} the head $w$ when $\can w$ is well-formed
and, for every list $\vec u$ of well-formed terms and every number
$m$,
\[
  \emptyset \vdash \can w\,\vec u = \bar m
  \quad\text{implies}\quad
  \emptyset \vdash t\,\vec u = \bar m .
\]
\end{defi}

\begin{lem}[Completeness, in the form proved by induction;
\isn{sri\_host0.sri\_complete}]
\label{lem:app-cmp}
\vp{classical}
At every table, at the empty bound list, for every extra rule, every
$L$, $K$ and step index:
\begin{enumerate}
\item if $t$ has the head $w$ and $t$ is well-formed, then $t$
  transfers $w$;
\item if $a$ has the value $v$ and $a$ is well-formed, then
  $\emptyset \vdash a = \bar v$.
\end{enumerate}
\end{lem}

\paragraph{Proof.}
One rule induction on the two judgments together (the induction
principle of \cref{def:app-eval}).  The well-formedness of every term
that occurs follows from the well-formedness of the term of the
clause and from the well-formedness of $\can w$ that the induction
hypothesis supplies; these side goals are bookkeeping and are not
mentioned again.

\emph{Heads that are terms: (H1), and a constant in (H5).}  The term
$t$ is $\can w$, and the implication of \cref{def:app-hok} is
trivial.

\emph{A head that collects an argument: (H2), and the second half of
(H5).}  The term is $t \cdot u$, where $t$ has the head $w_0$ and
the new head $w$ satisfies $\can w = \can{w_0} \cdot u$.  Let
$\emptyset \vdash \can w\,\vec u = \bar m$.  This formula is
$\emptyset \vdash \can{w_0}\,(u, \vec u\,) = \bar m$.  By the
induction hypothesis $t$ transfers $w_0$, so
$\emptyset \vdash t\,(u, \vec u\,) = \bar m$, which is
$\emptyset \vdash (t \cdot u)\,\vec u = \bar m$.

\emph{The $\beta$-clause for heads (H3).}  The term is $t \cdot u$,
where $t$ has the head $\lambda b$ and $b[u]$ has the head $w$.  By
the induction hypotheses, $t$ transfers $\lambda b$ and $b[u]$
transfers $w$.  Let $\emptyset \vdash \can w\,\vec u = \bar m$.  Then:
\begin{enumerate}
\item $\emptyset \vdash b[u]\,\vec u = \bar m$, since $b[u]$
  transfers $w$.
\item $((\lambda b) \cdot u)\,\vec u$ reduces to $b[u]\,\vec u$ by
  one head step, a $\beta$-step under the spine.
\item $\emptyset \vdash ((\lambda b) \cdot u)\,\vec u = \bar m$, by
  (Cv) from 1 and 2.
\item The formula of 3 is
  $\emptyset \vdash \can{\lambda b}\,(u, \vec u\,) = \bar m$.  Since
  $t$ transfers $\lambda b$,
  $\emptyset \vdash t\,(u, \vec u\,) = \bar m$, which is the claim
  for $t \cdot u$.
\end{enumerate}

\emph{The recursor clauses for heads (H4).}  The term is
$t \cdot m$, where $t$ has the head $\mathsf R\,g\,h$.  In the first
clause $m$ has the value $0$ and $g$ has the head $w$; in the second
$m$ has the value $k+1$ and
$c = h \cdot \bar k \cdot (\mathsf R \cdot g \cdot h \cdot \bar k)$
has the head $w$.  The induction hypothesis for the value of $m$
gives $\emptyset \vdash m = 0$, respectively
$\emptyset \vdash m = S\,\bar k$.  Let
$\emptyset \vdash \can w\,\vec u = \bar n$.  The induction hypothesis
for $g$, respectively $c$, gives
$\emptyset \vdash g\,\vec u = \bar n$, respectively
$\emptyset \vdash c\,\vec u = \bar n$.  The term
$(\mathsf R \cdot g \cdot h \cdot 0)\,\vec u$ reduces to
$g\,\vec u$, and
$(\mathsf R \cdot g \cdot h \cdot S\,\bar k)\,\vec u$ reduces to
$c\,\vec u$, by one head step under the spine; (Cv) gives the
equation with $\bar n$ for the redex.  \Cref{lem:app-eqtr}(2)
replaces the numeral scrutinee by $m$:
$\emptyset \vdash (\mathsf R \cdot g \cdot h \cdot m)\,\vec u = \bar n$.
This formula is
$\emptyset \vdash \can{\mathsf R\,g\,h}\,(m, \vec u\,) = \bar n$, and
the transfer of $\mathsf R\,g\,h$ by $t$ gives the claim for
$t \cdot m$.

\emph{The clauses (V1).}  For $0$: reflexivity.  For $S\,a$: the
induction hypothesis $\emptyset \vdash a = \bar n$ and (Eq) give
$\emptyset \vdash S\,a = S\,\bar n$.  For $a = b$ with the values $m$
and $n$: the induction hypotheses are $\emptyset \vdash a = \bar m$
and $\emptyset \vdash b = \bar n$.  If $m = n$, symmetry and
transitivity give $\emptyset \vdash a = b$, and (T) gives
$\emptyset \vdash (a = b) = \bar 1$.  If $m \ne n$, (Ne) gives
$\emptyset \vdash a \ne b$, the negation of $a = b$, and (F) gives
$\emptyset \vdash (a = b) = \bar 0$.

\emph{The clauses (V2).}  If $a$ has the value $\fls$, the induction
hypothesis $\emptyset \vdash a = \bar 0$ gives
$\emptyset \vdash \neg a$ by (F) and
$\emptyset \vdash (\neg a) = \bar 1$ by (T).  If $a$ has the value
$\tru$, the induction hypothesis gives $\emptyset \vdash a$ by (T),
then $\emptyset \vdash \neg\neg a$ by (Lg) and
$\emptyset \vdash (\neg a) = \bar 0$ by (F).  For a disjunction with
a true disjunct, (T) turns the induction hypothesis into the
disjunct, (Lg) gives the disjunction, and (T) gives the equation with
$\bar 1$.  For a disjunction with two false disjuncts, (F) gives
$\neg a$ and $\neg b$, (Lg) gives $\neg(a \vee b)$, and (F) gives the
equation with $\bar 0$.

\emph{The clauses (V3).}  These are the clauses (H3) and (H4) with a
value in the place of the head of the reduct, and the argument is the
same with the empty spine: the induction hypothesis for the reduct is
an equation $\emptyset \vdash b[u] = \bar v$ (respectively for $g$
and for $c$), (Cv) moves the equation to the redex,
\cref{lem:app-eqtr}(2) restores the scrutinee in the recursor
clauses, and the transfer of the head by $t$, at the spine that
consists of the one argument, gives
$\emptyset \vdash t \cdot u = \bar v$.

\emph{The clause (V4).}  The term is $t \cdot u$, where $t$ has the
head $\cA$, and the clause supplies a derivation of
$x\NN \vdash u \cdot x$.  By (Q),
$\emptyset \vdash \cA \cdot u$; by (T),
$\emptyset \vdash \cA \cdot u = \bar 1$, which is
$\emptyset \vdash \can{\cA}\,(u) = \bar 1$.  Since $t$ transfers
$\cA$, $\emptyset \vdash t \cdot u = \bar 1$.  The witnesses of the
clause and their induction hypotheses are not used: the certificate
is the whole evidence.

\emph{The clause (V5).}  The clause supplies a derivation of
$\emptyset \vdash \neg(u \cdot \bar\imath)$.  By (Q),
$\emptyset \vdash \neg(\cA \cdot u)$; by (F),
$\emptyset \vdash \cA \cdot u = \bar 0$; and the transfer of $\cA$ by
$t$ gives $\emptyset \vdash t \cdot u = \bar 0$.  The witness of the
clause is not used.

\emph{The new clause (V6).}  The term is $t \cdot b$, where $t$ has
the head $\hds{\kc k}{\vec t\,}$ with $\ar(\kc k)$ slots, each $t_i$
has a number $n_i$ as value, and the clause supplies a derivation of
$A \vdash b$ for $A = \ante(\kc k, \vec{\bar n})$.
\begin{enumerate}
\item $t$ transfers $\hds{\kc k}{\vec t\,}$ (induction hypothesis),
  and $\kc k \in K \subseteq E$ (\cref{lem:app-basic}(4)).  The canonical term
  $\kc k\,\vec t$ is well-formed, hence each slot $t_i$ is.
\item $\emptyset \vdash t_i = \bar n_i$ for every $i$, by the
  induction hypotheses for the slots.
\item Let $A' = \ante(\kc k, \vec t\,)$, well-formed by the
  bookkeeping condition.  Then $A' \vdash A'$ by the hypothesis rule,
  and $A' \vdash A$ by \cref{lem:app-eqtr}(1) with the equations of
  2 weakened to the context $A'$.
\item $A' \vdash b$, by cutting $A$ in the certificate $A \vdash b$,
  weakened to the context $A'$, against 3.
\item $\emptyset \vdash t_i\NN$ for every $i$, by (Eq) from 2.
\item $\emptyset \vdash \ri{\kc k}{\vec t}{b}$, by rule (I) from 4
  and 5.
\item $\emptyset \vdash \ri{\kc k}{\vec t}{b} = \bar 1$ by (T).
  The term $\ri{\kc k}{\vec t}{b}$ is
  $\can{\hds{\kc k}{\vec t\,}} \cdot b$, and the transfer of 1 at the
  spine $(b)$ gives $\emptyset \vdash t \cdot b = \bar 1$.
\end{enumerate}
The semantic half of the clause and the relation $L$ are not used.

\medskip
\noindent\textbf{\Cref{thm:complete}}
(\isn{sri\_host0.sri\_complete\_open}; at values
\isn{sri\_host0.sri\_complete\_val}).
\vp{classical}
\emph{At every table, at the empty bound list, for every extra rule,
every $L$ and every $K$: if $a$ is well-formed and has the value $v$,
then $\emptyset \vdash a = \bar v$; and if $c$ is well-formed and
$\models_{L,K} c$, then $\emptyset \vdash c$.}

\paragraph{Proof.}
The first claim is \cref{lem:app-cmp}(2).  For the second,
$\emptyset \vdash c = \bar 1$ by the first, and (T) gives
$\emptyset \vdash c$.

\medskip
The hosts of the main text are covered: the statement is proved for
an arbitrary extra rule, because the proof builds derivations from
the rules listed in \S\ref{app:pf-cmp-rules} and never analyzes a
derivation.  A derivation at the empty bound list is in particular
what the clause (V6) and the soundness proof ask for.

\subsubsection{The value congruence}
\label{app:pf-vcr}

Several cases of the soundness proof replace a subterm by a term with
the same value, at a place that may lie under binders and inside
certificates.  The replacement is described by a relation between
terms.

\begin{defi}[The value congruence; \isn{sri\_host.sri\_vcrd}, \isn{sri\_host.sri\_vcr}]
\label{def:app-vcr}
For a number $d$, the \emph{depth}, the relation $x \vcr{d} y$
between terms is the least relation with three clauses:
\begin{itemize}
\item[(val)] if $x$ and $y$ are well-formed and have the same value
  (each at some step index), then $x \vcr{d} y$, where under $d$
  enclosing binders $x$ and $y$ are read as terms that do not mention
  the $d$ bound variables;
\item[(var)] $v \vcr{d} v$ for every variable $v$;
\item[(op)] if $f$ is a term constructor that binds $e$ variables and
  $t_i \vcr{d+e} t'_i$ for every $i$, then
  $f(t_1, \ldots, t_n) \vcr{d} f(t'_1, \ldots, t'_n)$.
\end{itemize}
Write $x \approx y$ for $x \vcr{0} y$.
\end{defi}

A pair of terms related by (val) is called a \emph{site}.  In the
mechanization bound variables are de~Bruijn indices, and the site at
depth $d$ is the pair of the $d$-fold lifts of $x$ and $y$; this is
the precise sense of ``do not mention the $d$ bound variables''.  The
relation $\approx$ thus replaces any number of occurrences of valued
terms by terms of the same values, and no replaced term captures a
bound variable.  The sites are open or closed terms; a term with a
free variable has a value only when the evaluation does not reach the
variable.

\begin{lem}[Closure properties of the value congruence;
\isn{sri\_host.sri\_vcr\_refl}, \isn{sri\_host0.sri\_vcr\_swap}, \isn{sri\_host.sri\_vcr\_lift},
\isn{sri\_host.sri\_vcr\_subf1}, \isn{sri\_host.sri\_vcr\_bsub}]
\label{lem:app-vcr}
\vp{classical}
\begin{enumerate}
\item $t \vcr{d} t$ for every term $t$ and depth $d$.
\item \emph{Swap.}  If $x$ and $y$ are well-formed and have the same
  value, then $x \approx y$.
\item The relation at each depth is preserved when the free
  variables of both terms are shifted to make room for further bound
  variables (lifting).
\item If $\sigma$ and $\sigma'$ are substitutions with
  $\sigma(v) \approx \sigma'(v)$ for every variable $v$, then
  $\sigma t \approx \sigma' t$ for every term $t$.
\item If $u \approx u'$ and $b \vcr{1} b'$, then
  $b[u] \approx b'[u']$.
\end{enumerate}
\end{lem}

\paragraph{Proof.}
Part~1 is an induction on $t$ by (var) and (op).  Part~2 is the
clause (val) at depth $0$.  Part~3 is a rule induction on the
relation; in the case (val) the lifted pair is again a pair of
well-formed terms with a common value, because a value is stable
under lifting (\isn{sri\_host.rko\_lift\_stable}, a case of the stability of
values under substitutions with well-formed images,
\isn{sri\_host.rko\_subf\_stable}).  Part~4 is an induction on $t$: at a
variable the hypothesis applies, and under the binders of a
constructor the two substitutions are lifted and stay related by the lifting of related terms under a binder (\isn{sri\_host.sri\_vcr\_lift\_up}, the form of part~3 at the binder just passed, which uses no stability).  Part~5 combines the two ways in which $b[u]$ and $b'[u']$
differ (\isn{sri\_host.sri\_vcrd\_subf\_dec}): by rule induction on
$b \vcr{1} b'$, a site of $b$ does not mention the substituted
variable and is a site of the result, the substituted variable is
replaced by the related terms $u$, $u'$ (lifted under the binders passed, by \isn{sri\_host.sri\_vcr\_lift\_up}), and (op) is reapplied.  The index arithmetic of
parts~3 to~5 is bookkeeping with de~Bruijn lifting.

\medskip
The next lemma moves derivations along the relation.  It is the
place where completeness enters the congruence.

\begin{lem}[Transport of derivations; \isn{sri\_host0.sri\_vcr\_transport}]
\label{lem:app-vcrtr}
\vp{classical; an admissible rule of the host}
If $A \approx B$ and
$\Gamma \vdash A$, then $\Gamma \vdash B$.
\end{lem}

\paragraph{Proof.}
\emph{One site.}  Let $A \vcs{0} B$ say that $B$ results from $A$ by
the replacement at exactly one site (\isn{sri\_host.sri\_vcrsd}: the clause
(val), and a clause that descends into one argument of a
constructor).  If $A \vcs{0} B$ and $w$ is a variable free in neither
term, there are a term $q$ and a site $x$, $y$ with common value $n$
such that $A = q[w := x]$ and $B = q[w := y]$ (with $x$, $y$ lifted
under the binders above the site), and $q$ is well-formed if $A$ is
(\isn{sri\_host.sri\_vcrsd\_extract}, by rule induction).  Let
$\Gamma \vdash A$; then $A$ is well-formed.  Completeness at values
(\cref{thm:complete}) gives $\emptyset \vdash x = \bar n$ and
$\emptyset \vdash y = \bar n$, hence $\Gamma \vdash x = y$ by (Eq)
and weakening, and one substitution of equals at $q$ and $w$ gives
$\Gamma \vdash B$ (\isn{sri\_host0.sri\_vcrs\_transport}).

\emph{Many sites.}  If $A \approx B$, then $B$ results from $A$ by
finitely many one-site replacements: $A \approx B$ implies that $A$
and $B$ are related by the reflexive and transitive closure of
$\vcs{0}$ (\isn{sri\_host.sri\_vcr\_imp\_vcrs\_star}, by rule induction; in the
case (op) the arguments are replaced one after the other).  The
lemma follows by induction on the number of replacements.

\medskip
Heads are compared slot by slot.  Two heads are \emph{related}
(\isn{sri\_host0.sri\_hrel}) when they have the same form and related parts:
$\lambda b$ and $\lambda b'$ with $b \vcr{1} b'$; $\mathsf R$ and
$\mathsf R$; $\mathsf R\,g$ and $\mathsf R\,g'$ with $g \approx g'$;
$\mathsf R\,g\,h$ and $\mathsf R\,g'\,h'$ with $g \approx g'$ and
$h \approx h'$; $\cA$ and $\cA$; $\hds{\kc k}{\vec t\,}$ and
$\hds{\kc k}{\vec t'}$ with the same constant, the same number of
slots and $t_i \approx t'_i$ for every $i$.

\begin{lem}[The congruence theorem; \isn{sri\_host0.rkh\_vcr},
\isn{sri\_host0.rko\_vcr}; packaged as \isn{sri\_host0.rkh\_vcr\_ex}, \isn{sri\_host0.rko\_vcr\_ex}]
\label{lem:app-cong}
\vp{classical}
At every table, at the empty bound list, for every extra rule, every
$L$ and $K$, and all terms $x$, $z$ with $x \approx z$:
\begin{enumerate}
\item if $x$ has the head $w$, then $z$ has a head related to $w$;
\item if $x$ has the value $v$, then $z$ has the value $v$.
\end{enumerate}
\end{lem}

\paragraph{Proof.}
One rule induction on the two judgments for $x$ together; the
statement proved for each judgment is quantified over all $z$ with
$x \approx z$.  In each clause, $x \approx z$ is analyzed by the
last clause of \cref{def:app-vcr}, which is (val) or (op), since $x$
is not a variable.  The mechanization states the analysis once for
each term constructor (\isn{sri\_host0.sri\_vcr\_appE}, \isn{sri\_host0.sri\_vcr\_lamE},
\isn{sri\_host0.sri\_vcr\_0E}, \isn{sri\_host0.sri\_vcr\_sucE}, \isn{sri\_host0.sri\_vcr\_eqE},
\isn{sri\_host0.sri\_vcr\_notE}, \isn{sri\_host0.sri\_vcr\_orE}, \isn{sri\_host0.sri\_vcr\_RE},
\isn{sri\_host0.sri\_vcr\_AE}, \isn{sri\_host0.sri\_vcr\_cE}).

\emph{The case (val), in every clause.}  The whole term $x$ is a
site: $x$ and $z$ are well-formed and have a common value $n$.  If
the judgment at hand is a value judgment, $x$ has the value $v$ of
the clause, so $n = v$ by the uniqueness of values
(\cref{lem:app-basic}(2)), and $z$ has the value $v$.  If the
judgment at hand is a head judgment, $x$ has a head and the value
$n$, which is excluded: no term has both a head and a value
(\isn{sri\_host.rko\_gwhev\_excl}, a consequence of the statement
\isn{sri\_host.rko\_unique\_excl} that the proof of uniqueness establishes).  For the terms $\lambda b$,
$\mathsf R$, $\cA$ and a constant $\kc k$ of $E$ this exclusion
shows that only the case (op) occurs; a constant by itself has no
value (\isn{sri\_host.rko\_c}) and is related only to itself.

\emph{The case (op).}  The term $z$ has the form of $x$ with related
arguments, and the clause is rebuilt for $z$ from the induction
hypotheses.  The choice of a common step index for several judgments
of $z$ is bookkeeping (monotonicity, \cref{lem:app-basic}(1), and
\isn{sri\_host.sri\_common\_bound} for a list of slots).

\emph{(H1), and the constant in (H5).}  $z$ is $\lambda b'$ with
$b \vcr{1} b'$, or $\mathsf R$, $\cA$, $\kc k$ itself; $z$ is its
own head by the same clause, and the heads are related.

\emph{(H2), and the second half of (H5).}  $x = t \cdot u$ and
$z = t' \cdot u'$ with $t \approx t'$ and $u \approx u'$.  By the
induction hypothesis $t'$ has a head related to the head of $t$,
which therefore has the same form with related parts; the clause
applies to $t' \cdot u'$, and the new heads are related because
$u \approx u'$.

\emph{(H3) and the first clause of (V3).}  $x = t \cdot u$ where $t$
has the head $\lambda b$, and $z = t' \cdot u'$.  By the induction
hypothesis $t'$ has a head $\lambda b'$ with $b \vcr{1} b'$.  By
\cref{lem:app-vcr}(5), $b[u] \approx b'[u']$.  The induction
hypothesis for $b[u]$, at the term $b'[u']$, gives $b'[u']$ a related
head, respectively the same value, and the clause applies to
$t' \cdot u'$.

\emph{(H4) and the recursor clauses of (V3).}  $x = t \cdot m$ where
$t$ has the head $\mathsf R\,g\,h$, and $z = t' \cdot m'$.  The
induction hypothesis gives $t'$ a head $\mathsf R\,g'\,h'$ with
$g \approx g'$, $h \approx h'$, and gives $m'$ the value of $m$.  If
this value is $0$, the induction hypothesis for $g$ at $g'$ gives the
head or value.  If it is $k+1$, the terms
$h \cdot \bar k \cdot (\mathsf R \cdot g \cdot h \cdot \bar k)$ and
$h' \cdot \bar k \cdot (\mathsf R \cdot g' \cdot h' \cdot \bar k)$
are related by (op) and reflexivity at the numeral and at
$\mathsf R$, and the induction hypothesis at the second term gives
the head or value.  The clause applies to $t' \cdot m'$.

\emph{(V1) and (V2).}  The arguments of $z$ have the values of the
arguments of $x$ by the induction hypotheses, and the same clause
gives $z$ the value of $x$.

\emph{(V4).}  $x = t \cdot u$ where $t$ has the head $\cA$, with a
certificate $x_0\NN \vdash u \cdot x_0$ for a variable $x_0$ not
free in $u$, and with witnesses.  $z = t' \cdot u'$ with
$t \approx t'$ and $u \approx u'$, and $t'$ has the head $\cA$ by
the induction hypothesis.  The certificate for $u'$ is obtained by
\cref{lem:app-vcrtr}:
$u \cdot x_0 \approx u' \cdot x_0$ by (op), where $u$ and $u'$ are
lifted to make room for $x_0$ and stay related by
\cref{lem:app-vcr}(3); hence $x_0\NN \vdash u' \cdot x_0$ is
derivable.  The witness at $n$ is the induction hypothesis for the
witness $u \cdot \bar n$ at the related term $u' \cdot \bar n$.  The
clause (V4) applies to $t' \cdot u'$.

\emph{(V5).}  As (V4): $\neg(u \cdot \bar\imath) \approx
\neg(u' \cdot \bar\imath)$, so \cref{lem:app-vcrtr} gives the
certificate $\emptyset \vdash \neg(u' \cdot \bar\imath)$, and the
induction hypothesis for the witness gives $u' \cdot \bar\imath$ the
value $\fls$.

\emph{The new clause (V6).}  $x = t \cdot b$ where $t$ has the head
$\hds{\kc k}{\vec t\,}$, the slots have the values $\vec n$, the
certificate is $A \vdash b$ for $A = \ante(\kc k, \vec{\bar n})$,
and the semantic half is ``$L(\lv(\kc k), A)$ implies that $b$ is
true''.  $z = t' \cdot b'$ with $t \approx t'$ and $b \approx b'$.
\begin{enumerate}
\item By the induction hypothesis $t'$ has the head
  $\hds{\kc k}{\vec t'}$ with $t_i \approx t'_i$ for every $i$.
\item By the induction hypotheses for the slots, $t'_i$ has the
  value $n_i$.  The antecedent instance of the clause for $z$ is
  therefore the same term $A$, and the hypothesis of the semantic
  half is the same.
\item $A \vdash b'$ by \cref{lem:app-vcrtr} from $A \vdash b$.  The
  replacement acts on the consequent only.
\item Under the hypothesis $L(\lv(\kc k), A)$ the semantic half
  gives that $b$ is true together with the induction hypothesis for
  that judgment, which at the term $b'$ gives that $b'$ is true.
\end{enumerate}
The clause (V6) applies to $t' \cdot b'$.

\medskip
\Cref{lem:app-vcrtr} is used in the cases (V4), (V5) and (V6) only,
at the certificates.  Since \cref{lem:app-vcrtr} rests on
completeness, the congruence theorem is proved at the empty bound
list, like completeness.

\begin{cor}[Congruence of antecedents; \isn{sri\_host0.sri\_cong\_ante},
by \isn{sri\_host0.sri\_cong\_ante\_gen}]
\label{cor:app-congante}
\vp{classical}
Let $\kc k \in E$, and let the slots $\vec t$, $\ar(\kc k)$ in
number, be well-formed and have the values $\vec n$.  Then
$\models_{L,K} \ante(\kc k, \vec t\,)$ iff
$\models_{L,K} \ante(\kc k, \vec{\bar n})$.
\end{cor}

\paragraph{Proof.}
By \cref{lem:app-vcr}(2), $t_i \approx \bar n_i$ and
$\bar n_i \approx t_i$ for every $i$: both terms are well-formed and
have the value $n_i$ (\cref{lem:app-basic}(3)).  Let
$v_1, \ldots, v_n$ be distinct variables.  Antecedents commute with
substitution (the bookkeeping condition), so
$\ante(\kc k, \vec t\,)$ and $\ante(\kc k, \vec{\bar n})$ are the
images of the one term $\ante(\kc k, \vec v\,)$ under the
substitutions that map $v_i$ to $t_i$, respectively to $\bar n_i$,
and every other variable to itself.  The two substitutions are
related at every variable, so
$\ante(\kc k, \vec t\,) \approx \ante(\kc k, \vec{\bar n})$ by
\cref{lem:app-vcr}(4), and likewise in the other direction
(\isn{sri\_host0.sri\_cong\_ante\_gen}).  \Cref{lem:app-cong}(2) at the value
$\tru$ gives both implications.

\subsubsection{Head steps}
\label{app:pf-hstep}

\begin{lem}[Head steps and the evaluation; \isn{sri\_host.sri\_hstepx\_subf},
\isn{sri\_host.sri\_hstep\_sim} with \isn{sri\_host.sri\_hstep\_rko},
\isn{sri\_host.sri\_hstep\_rev} with \isn{sri\_host.sri\_hstep\_rev\_rko},
\isn{sri\_host.sri\_F\_no\_hstep}]
\label{lem:app-hstep}
\vp{classical}
At every table and every bound list, for every $L$ and $K$, let $c$
reduce to $c'$ by one head step of the extended language.
\begin{enumerate}
\item For every substitution $\sigma$ with well-formed images,
  $\sigma c$ reduces to $\sigma c'$ by one head step.
\item Every value of $c'$ is a value of $c$, and every head of $c'$
  is a head of $c$.
\item Every value of $c$ is a value of $c'$, and every head of $c$
  is a head of $c'$.
\item $c$ is not a rule-implication $\ri{\kc k}{\vec t}{b}$ with
  $\kc k \in E$.
\end{enumerate}
\end{lem}

\paragraph{Proof.}
Each part is an induction on the head step with its four clauses
(\S\ref{app:pf-cmp-rules}).

\emph{Part~1.}  A substitution maps each redex to a redex of the
same clause and the reduct to the reduct, the numeral of the third
clause being closed; the side conditions hold because $\sigma$ has
well-formed images.  The commutation of $\sigma$ with $b[t]$ is
bookkeeping.

\emph{Part~2.}  A $\beta$-step: $(\lambda b) \cdot t$ has the head
$\lambda b$ of its function part by (H1), so a value or head of
$b[t]$ is one of $(\lambda b) \cdot t$ by (V3), respectively (H3).
A recursor step at $0$: $\mathsf R \cdot g \cdot h$ has the head
$\mathsf R\,g\,h$ by (H1) and (H2), and $0$ has the value $0$, so a
value or head of $g$ is one of
$\mathsf R \cdot g \cdot h \cdot 0$ by the recursor clauses.  A
recursor step at $S\,\bar n$: the same with the value $n+1$ of
$S\,\bar n$.  A step in the function part, $t \cdot u$ to
$t' \cdot u$: every clause that gives $t' \cdot u$ a value or a head
has a premise that $t'$ has some head $w$, and its other premises do
not mention $t'$.  By the induction hypothesis $t$ has the head $w$,
and the same clause applies to $t \cdot u$.

\emph{Part~3.}  The converse rests on reading the clauses backward
(\cref{lem:app-basic}(5)) and on uniqueness.  A $\beta$-step: a
value or head of $(\lambda b) \cdot t$ comes from a clause for an
application whose first premise gives $\lambda b$ a head; that head
is $\lambda b$, so the clause is (V3) or (H3), and its second
premise is the value or head of $b[t]$.  A recursor step: the
function part $\mathsf R \cdot g \cdot h$ has the head
$\mathsf R\,g\,h$ and no other (\isn{sri\_host.rkh\_Rgh\_inv}), so the clause
is a recursor clause; the scrutinee $0$ has the value $0$ only, and
$S\,\bar n$ the value $n+1$ only, which fixes the clause, and its
last premise is the value or head of the reduct.  A step in the
function part: the clause that gives $t \cdot u$ its value or head
is read backward (the case list has the clauses (H2)--(H5) and
(V3)--(V6)); in each case the premise that $t$ has a head $w$ gives,
by the induction hypothesis, that $t'$ has the head $w$, and the
clause applies to $t' \cdot u$.

\emph{Part~4.}  The function part of a redex of the first three
clauses is a $\lambda$-term or a recursor term, and a step in the
function part of $\kc k\,\vec t \cdot b$ would be a step of
$\kc k\,\vec t$; by induction on the head step, for every list of arguments, a constant applied to arguments has no head step (\isn{sri\_host.sri\_spine\_no\_hstep}).

\medskip
Parts~2 and~3 use no certificate: a head step changes the function
part of an application, and the certificates of (V4)--(V6) speak of
the argument.

\begin{lem}[$\NN$ and values; \isn{sri\_host.sri\_tru\_N}]
\label{lem:app-truN}
\vp{classical}
The term $t\NN$, which is $t = t$, is true iff $t$ has a number as
value.
\end{lem}

\paragraph{Proof.}
If $t = t$ is true, reading (V1) backward gives $t$ a value.  If $t$
has the value $n$, the clause (V1) for equations gives $t = t$ the
truth value of $n = n$.

\subsubsection{Disjunction, witnesses and read-back}
\label{app:pf-props}

This part uses soundness (\cref{thm:sound}), and with it a valued
order package; $\models$ is the evaluation at the level evaluation
$\Lev$ and at all constants.  The first lemma reads the clause (V6)
in both directions.

\begin{lem}[The value clause of a rule-implication;
\isn{sri\_host.sri\_clause\_E}, \isn{sri\_host.sri\_clause\_I}]
\label{lem:app-clause}
\vp{classical}
For every $L$ and $K$ and every $\kc k \in E$:
\begin{enumerate}
\item If $\ri{\kc k}{\vec t}{b}$ is true, then $\vec t$ has
  $\ar(\kc k)$ members, and there are numbers $\vec n$ such that each
  $t_i$ has the value $n_i$,
  $\ante(\kc k, \vec{\bar n}) \vdash b$ is derivable, and
  $L(\lv(\kc k), \ante(\kc k, \vec{\bar n}))$ implies that $b$ is
  true.
\item Conversely, if $\kc k \in K$, the list $\vec t$ has
  $\ar(\kc k)$ members with the values $\vec n$, and the last two
  conditions of part~1 hold, then $\ri{\kc k}{\vec t}{b}$ is true.
\end{enumerate}
\end{lem}

\paragraph{Proof.}
The term is $(\kc k\,\vec t\,) \cdot b$.  By induction on the list
$\vec t$, the term $\kc k\,\vec t$ has no head other than
$\hds{\kc k}{\vec t\,}$ (\isn{sri\_host.rkh\_spine\_c\_inv}, reading (H5)
backward), and has this head when $\kc k \in K$ and $\vec t$ has at
most $\ar(\kc k)$ members (\isn{sri\_host.rkh\_spine\_cI}).  Part~1 reads the
clauses for an application backward; the head of the function part
leaves the clause (V6).  Part~2 is the clause (V6) at a common step
index for the slots and the certificate.

\medskip
\noindent\textbf{\Cref{cor:props}}
(\isn{sri\_sound.sri\_disj\_prop}, \isn{sri\_sound.sri\_not\_all\_witness},
\isn{sri\_sound.sri\_ri\_iff}; for the host of the main text
\isn{sgf\_hostv.sgf\_disj\_prop}, \isn{sgf\_hostv.sgf\_not\_all\_witness},
\isn{sgf\_hostv.sgf\_ri\_iff}).
\vp{classical}
\emph{Let $T$ be a table over a valued order package.
(1)~If $\emptyset \hst{T} a \vee b$, then $\emptyset \hst{T} a$ or
$\emptyset \hst{T} b$.
(2)~If $\emptyset \hst{T} \neg(\cA \cdot u)$, then
$\emptyset \hst{T} \neg(u \cdot \bar n)$ for some number $n$.
(3)~For $\kc k \in E$ and numbers $\vec n$, $\ar(\kc k)$ in number,
$\emptyset \hst{T} \ri{\kc k}{\vec{\bar n}}{b}$ iff
$\ante(\kc k, \vec{\bar n}) \hst{T} b$.}

\paragraph{Proof.}
The three parts are proved for every extra rule that satisfies its
soundness obligation (\S\ref{app:pf-ind}); for the host of the main
text the obligation is \cref{prop:app-fix}.

(1)~The term $a \vee b$ is derivable, hence well-formed, and so are
$a$ and $b$.  By soundness (\cref{thm:sound}, in the form
\isn{sri\_sound.sri\_provable\_true}) $a \vee b$ is true.  Reading (V2)
backward, $a$ is true or $b$ is true, and completeness
(\cref{thm:complete}) gives $\emptyset \vdash a$ or
$\emptyset \vdash b$.

(2)~By soundness $\neg(\cA \cdot u)$ is true; reading (V2) backward,
$\cA \cdot u$ has the value $\fls$.  Reading the clauses for an
application backward at the head $\cA$, the value comes from (V4) or
(V5); (V4) gives the value $\tru$, so the clause is (V5), and its
certificate is a derivation of
$\emptyset \vdash \neg(u \cdot \bar\imath)$ for a number $i$.
Completeness is not used: the witness is read off the certificate.

(3)~From left to right: by soundness the rule-implication is true,
and \cref{lem:app-clause}(1) gives numbers $\vec n'$ that are values
of the slots $\vec{\bar n}$, with
$\ante(\kc k, \vec{\bar n}') \vdash b$ derivable.  A numeral has no
value but its number (\cref{lem:app-basic}(3)), so $\vec n' = \vec n$
(\isn{sri\_sound.sri\_num\_vals}).  From right to left: rule (I) at the slots
$\vec{\bar n}$, whose premises $\emptyset \vdash \bar n_i\NN$ are
derivable by (Q).  The direction from right to left uses neither
soundness nor a property of the package.

\subsubsection{What is not shown}
\label{app:pf-complete-not}

\begin{itemize}
\item Well-formedness side goals, the commutation of substitutions
  and the index arithmetic of the de~Bruijn representation are
  bookkeeping; they are compressed, and the text says so where this
  occurs.
\item Completeness (\cref{thm:complete}) is stated at the empty
  bound list, where rule (I) has no bound premises; the section
  states it at no other bound list.
\item \Cref{cor:props} uses soundness and is stated at a valued
  order package and an extra rule that satisfies its soundness
  obligation; the section states none of its three parts at a
  package that is not valued.
\end{itemize}

\providecommand{\sfourfam}[1]{h_{#1}}                       %
\providecommand{\sfourH}[1]{\Hlt{#1}}                       %
\providecommand{\sfourNH}{\overline{K}}                     %

\providecommand{\sfourok}[2]{\mathrm{ok}_{#1}(#2)}          %

\subsection{The empty table, proof-groundedness, enumerability, and the scan criterion}
\label{app:s4-top}

This section proves the results of \S\ref{sec:sound} that follow
\cref{cor:props}, namely \cref{thm:empty}, \cref{thm:pg} and
\cref{prop:re}, and the criterion \cref{prop:scan} of
\S\ref{sec:rows}.  The proofs of \cref{thm:complete} and
\cref{cor:props} are in \S\ref{app:pf-complete} and
\S\ref{app:pf-props}, and the present section cites them.  The
conventions on Isabelle names are those of the head of this
appendix.  Five names of this section are declared at the top level
and carry no qualifier: \isn{diagK}, \isn{not\_rens\_compl\_diagK},
\isn{renp}, \isn{sgm\_renp\_section} and \isn{sri\_ok}.

\subsubsection{The empty table}
\label{app:s4-empty}

\Cref{thm:empty} has two parts with two different proofs: an
equation between two step relations at the empty set of constants,
proved by cases on the rows, and an inclusion at every table, proved
through the closure properties of the host's entailment.

\paragraph{The step relations.}
The step relation of the host with an extra rule $X$ has six kinds
of rows (Definition~\ref{def:host}, \isn{sri\_host.sri\_derives\_def}):
the rows of \rga; the rows of \rga that mention well-formedness,
stated a second time with well-formedness in the extended language
(\isn{sri\_tab.sri\_wrows}); number induction at a formula of the
extended language (\isn{sri\_tab.sri\_nind}); rule (I); rule (E);
and $X$.  In the host of the main text $X$ is the fixed-point rule
over the full grammar (\isn{sri\_tab.sgf\_gfix}).  \iga's step relation
(\isn{gi.derives}) consists of the rows of \rga and of the
fixed-point rule~\eqref{eq:gfix} at \iga's grammar
(\isn{gi.pr\_gfix}); \isn{gi} is the locale of \iga.  The locale
\isn{sgf\_host} is the host with the fixed-point rule at an
arbitrary bound list.

\begin{lem}[The rows at the empty set of constants;
\isn{sgf\_host.sgv\_e0\_pos}, \isn{sgf\_host.sgv\_e0\_step\_gi},
\isn{sgf\_host.sgv\_e0\_step\_rev}]
\label{lem:s4-e0}
\vp{classical}
\begin{enumerate}
\item If $E = \emptyset$, then a term that is positive in the
  full grammar is positive in \iga's grammar, at every depth of
  the recursion variable.
\item At a host with the fixed-point rule and $E = \emptyset$, every
  step of the host is a step of \iga.
\item At every host with the fixed-point rule, every step of \iga is
  a step of the host.
\end{enumerate}
\end{lem}

\paragraph{Proof.}
(1)~By induction on the derivation of positivity, simultaneously
with negativity.  Every clause of the full grammar except the
added clause is a clause of \iga's grammar.  The added clause speaks
of a rule-implication $\ri{\kc k}{\vec s}{b}$ with $\kc k \in E$,
and has no instance when $E$ is empty.

(2)~By cases on the kind of the row.  A row of \rga is a row of \iga
(\isn{gi.derives\_embed}).  Well-formedness in the extended language
over the empty set of constants is well-formedness in \rga's
language (\isn{rga\_syntax.wftx\_empty}); so a restated row is the row of \rga
that the restated row copies (\isn{sri\_host.sri\_empty\_wrows}, by
cases on the rows), and number induction at the extended language is
\rga's number induction (\isn{sri\_host.sri\_empty\_nind}).  Rules
(I) and (E) carry the side condition $\kc k \in E$ and have no
instance (\isn{sri\_host.sri\_empty\_I},
\isn{sri\_host.sri\_empty\_E}); the first of the two facts holds at every bound list.  A step of the
fixed-point rule is a step of \iga's fixed-point rule: the body is
positive in \iga's grammar by part~1, the body and the motive are
well-formed in \rga's language, and the fixed-point term and the
substitution of the motive into the body are the same terms in both
rules (\isn{rga.sgf\_Gfix\_eq}, \isn{rga.sgf\_asub\_eq}).

(3)~By cases on \iga's step (\isn{gi.derives.cases}).  A row of \rga
is a row of the host (\isn{sri\_host.sri\_dI\_rga}).  A step of
\iga's fixed-point rule is a step of the host's fixed-point rule
(\isn{sri\_tab.sgf\_gfix\_of\_iga}): \iga's grammar is contained in
the full grammar (\isn{sri\_tab.sgf\_iga\_pos\_incl}, by induction on the
derivation of positivity), and well-formedness in \rga's language
implies well-formedness in the extended language.  Part~3 uses no
hypothesis on $E$.

\medskip
\noindent\textbf{\Cref{thm:empty}, first part}
(\isn{rga.sgv\_empty\_step}, \isn{rga.sgv\_empty\_iga}).
\vp{classical}
\emph{For every arity function and every antecedent function, the
step relation with the empty set of constants, the fixed-point rule
as the extra rule and the empty bound list equals \iga's step
relation.  Hence $\Gamma \hst{\emptyset} c$ if and only if
$\Gamma \igad c$.}

\paragraph{Proof.}
The step relation does not have the order package or the ranks among
its parameters (\S\ref{sec:host}), and the statement names neither.
The proof supplies both, to place the relation inside the locale of
\cref{lem:s4-e0}: over the numeral package, the empty set of
constants with the given arities and antecedents is a table, because
every table condition speaks of a constant $\kc k \in E$
(\isn{rga.sri\_host\_empty}, stated at arbitrary ranks and for the
host with no extra rule; the proof takes rank $0$).  Parts~2 and~3 of
\cref{lem:s4-e0} at this host and at the empty bound list give the
two inclusions between the step relations.  Entailment is defined
from the step relation alone, as the existence of a valid proof
list, so equal step relations have equal entailments.

\paragraph{The form of the statement.}
The equation is an equation of step relations at the empty bound
list and with the fixed-point rule as the extra rule.  The statement
of \cref{thm:empty} in the main text speaks of ``the host'', which
there means exactly this choice of parameters.  With no extra rule,
the step relation at the empty set of constants equals \rga's step
relation and not \iga's (\isn{sri\_host.sri\_empty\_derives}); the
proof is the cases of part~2 of \cref{lem:s4-e0} for the five kinds
of step other than the extra rule.

\medskip
\noindent\textbf{\Cref{thm:empty}, second part}
(\isn{rga.sgv\_iga\_incl\_tab}).
\vp{classical}
\emph{At every table $T$ over an order package and at every bound
list, $\Gamma \igad c$ implies that the host with the fixed-point
rule derives $\Gamma \vdash c$.}

\paragraph{Proof.}
The mechanized proof does not go through the step relations.  The
proof goes through a characterization of \iga's entailment that the
\iga development provides: a locale \isn{gcalc\_gfix} of relations
between contexts and terms that are closed under each rule of \rga
and under the fixed-point rule at \iga's grammar, each closure
property stated as an implication between judgments of the relation.
The imported fact is
\begin{quote}
\isn{gcalc\_gfix.gi\_embed}: \emph{if a relation $\appentR$
satisfies \isn{gcalc\_gfix}, then $\Gamma \igad c$ implies
$\Gamma \appentR c$.}
\end{quote}
The proof of this fact belongs to the \iga development and is not
transcribed here.

The relation used is the host's entailment restricted to conclusions
of \rga's language (\isn{sri\_host.sgv\_entR}):
\[
  \Gamma \appentR c
  \quad\text{iff}\quad
  \Gamma \vdash c \ \text{and}\ c \ \text{is well-formed in \rga's
  language}.
\]
\begin{enumerate}
\item The relation $\appentR$ is closed under each rule of \rga
  (\isn{sri\_host.sgv\_gcalc}).  Each closure property is the
  corresponding derived rule of the host's entailment, which the
  host has because the rows of \rga are rows of the host; the second
  conjunct of the conclusion is a well-formedness side goal.  This
  step is bookkeeping, one clause per rule.
\item The relation $\appentR$ is closed under the fixed-point rule
  at \iga's grammar (\isn{sgf\_hostG.sgv\_gcalc\_gfix}).  The locale
  \isn{sgf\_hostG} is a host whose entailment has the fixed-point
  rule at \iga's grammar as a derived rule; the host with the
  fixed-point rule is an instance, because the host's rule at the
  full grammar (\isn{sgf\_host.sgf\_ir\_gfix}) applies to every
  body of \iga's grammar by the containment of the grammars
  (\isn{sri\_tab.sgf\_iga\_pos\_incl}).  The locale
  \isn{gcalc\_gfix} states the rule for a body with parameters, as
  the assumption of \isn{sgf\_hostG} already does; the passage from
  the host's entailment to the restricted entailment
  (\isn{sgf\_hostG.sgv\_ir\_gfix\_par}) adds the well-formedness
  conjunct (\isn{rga\_syntax.wft\_wftx}) and is bookkeeping.
\end{enumerate}
The imported fact now gives $\Gamma \appentR c$
(\isn{sgf\_hostG.sgv\_iga\_incl}), and the first conjunct is the
claim.  The proof uses no property of the bound list, no property of
the order package beyond the table conditions that make the host a
host, and no soundness.

Part~3 of \cref{lem:s4-e0} gives a second route to the same
inclusion: every step of \iga is a step of the host, so every valid
proof list of \iga is a valid proof list of the host.  The
mechanization checks the inclusion of the steps and does not state
the induction on the proof list as a lemma of its own; the statement
\isn{rga.sgv\_iga\_incl\_tab} is proved by the route through the
closure properties.

\subsubsection{Proof-groundedness}
\label{app:s4-pg}

\paragraph{The predicate as mechanized.}
The predicate \isn{rga.sgm\_pg} of Definition~\ref{def:pg} is the
conjunction of three conditions on an order package, a set of
constants with arities, ranks and antecedents, and an extra rule
$X$:
\begin{enumerate}
\item[(a)] the data form a host (\isn{sri\_host}): a table over the
  package, with an extra rule that is monotone in the proof list and
  whose conclusions are well-formed in the extended language;
\item[(b)] the function that checks whether a judgment follows by
  one step from a proof list, at the empty bound list, is primitive
  recursive on codes;
\item[(c)] for every $c$ well-formed in the extended language,
  $\emptyset \vdash c$ if and only if $c$ is true in the host's
  certificate evaluation (Definition~\ref{def:app-eval}).
\end{enumerate}
Definition~\ref{def:pg} in the main text states (b) and (c) and
takes (a) from its opening words ``the host at a table $T$ with
extra rule $X$''; the bound list of (b) and (c) is the empty one.

\begin{lem}[Proof-groundedness and soundness;
\isn{rga.sgm\_pg\_iff}]
\label{lem:s4-pgiff}
\vp{classical}
Let the data form a host over a valued order package, with a
primitive recursive step check.  Then the host is proof-grounded if
and only if the extra rule satisfies its soundness obligation, that
is, if and only if the host is sound in the sense of
\S\ref{app:pf-ind} (\isn{sri\_sound}).
\end{lem}

\paragraph{Proof.}
Conditions (a) and (b) are hypotheses, so the claim is that
condition (c) is equivalent to soundness.  This equivalence is the
fact \isn{sri\_hostv0.sri\_sound\_iff\_truths}, which the
mechanization proves in three steps.

From soundness to (c): the direction from left to right of (c) is
\cref{thm:sound} in the form ``a well-formed term derivable from no
hypothesis is true'' (\isn{sri\_sound.sri\_provable\_true}), and the
direction from right to left is completeness (\cref{thm:complete}),
which holds with no soundness assumed.

From (c) to soundness: the soundness obligation asks that every
instance of the extra rule whose premises lie in a valid proof list
and whose context is well-formed be \emph{witnessed}, that is, true
under every well-formed substitution that makes the hypotheses true.
Such an instance is a derivable judgment $H \vdash c$.  Let $\sigma$
be a well-formed substitution that makes every member of $H$ true.
The entailment is closed under substitution
(\isn{kS.ir\_subf}), so $\sigma H \vdash \sigma c$.  Each member of
$\sigma H$ is true and well-formed, hence derivable from no
hypothesis by completeness.  Cut against these derivations
(\isn{kS.ir\_cut\_set}) gives $\emptyset \vdash \sigma c$
(\isn{sri\_host0.sri\_eq\_inst\_thm}).  The term $\sigma c$ is
well-formed because a derivable conclusion is, and the direction
from left to right of (c) makes $\sigma c$ true
(\isn{sri\_host0.sri\_T\_imp\_ent},
\isn{sri\_hostv0.sri\_T\_imp\_sound}).

\medskip
The other half of the theorem is the step check.  The coders of a
table are stated as a locale.

\begin{defi}[Coded table; \isn{sri\_tab\_re}, \isn{sri\_tab\_rev}]
\label{def:s4-coded}
A table $(E, \ar, \lv, \ante)$ over an order package is \emph{coded}
by two functions $\ar^{\circ}$ and $\ante^{\circ}$ on numbers when
membership in $E$ is primitive recursive on codes, $\ar^{\circ}$ and
$\ante^{\circ}$ are primitive recursive,
$\ar^{\circ}(\kc k, y) = \ar(\kc k)$ for every $\kc k \in E$ and
every $y$, and $\ante^{\circ}$ maps $\kc k \in E$ and the code of a
list $\vec t$ of the length $\ar(\kc k)$ to the code of
$\ante(\kc k, \vec t\,)$.  The locale \isn{sri\_tab\_re} is a coded
table; the locale \isn{sri\_tab\_rev} is a coded table over a valued
order package.
\end{defi}

A table with primitive recursive coders, in the words of the main
text, is a coded table.  The definition does not ask that the rank
function be computable: the step relation does not read the ranks.
Every table with a finite set of constants is coded
(\isn{rga.sri\_tab\_re\_fin}): membership and the arity are coded by
a case distinction over the finitely many constants, and the
antecedent coder is the antecedent at template slots under the
substitution of the slots.

\begin{lem}[The step check; \isn{sri\_tab\_re.sgm\_n2pr\_der},
\isn{sri\_tab\_re.n2pr\_sgf\_gfix},
\isn{sri\_tab\_re.sgm\_gfix\_n2pr\_der}]
\label{lem:s4-step}
\vp{classical}
At a coded table:
\begin{enumerate}
\item for every extra rule $X$ such that the data with $X$ form a
  host (the extra rule is monotone in the proof list and has
  well-formed conclusions) and $X$ has a primitive recursive
  detector on codes, the step check of the host with $X$ at the
  empty bound list is primitive recursive;
\item the fixed-point rule over the full grammar has a primitive
  recursive detector;
\item hence the step check of the host with the fixed-point rule is
  primitive recursive.
\end{enumerate}
The lemma uses no valued package and no soundness.
\end{lem}

\paragraph{Proof.}
(1)~The step relation is the disjunction of its six kinds of rows,
and a disjunction of primitive recursive predicates is primitive
recursive.  The detector of \rga's rows is imported from the \rga
development (\isn{rga.n2pr\_derives}; not transcribed).  The
detectors of the restated rows and of number induction
(\isn{sri\_tab\_re.n2pr\_rk\_wrows},
\isn{sri\_tab\_re.n2pr\_rk\_nind}) are the detectors of the
corresponding rows of \rga with the test for well-formedness in the
extended language, which reads the membership coder.  The detectors
of rules (I) and (E) (\isn{sri\_tab\_re.n2pr\_rkd\_I},
\isn{sri\_tab\_re.n2pr\_rkd\_E}) decode the conclusion or the premise as a
rule-implication $\ri{\kc k}{\vec t}{b}$, test $\kc k \in E$ with
the membership coder, compare the length of $\vec t$ with
$\ar^{\circ}$, compute the code of the antecedent with
$\ante^{\circ}$, and search the proof list for the premises.  The
two rules are first rewritten into a form whose premises are found
in the proof list, for (I) by lookup and for (E) by bounded search
(\isn{sri\_tab\_re.rkd\_I\_iff}, \isn{sri\_tab\_re.rkd\_E\_iff}).
The sixth detector is the hypothesis on $X$.

(2)~The side conditions of the fixed-point rule are well-formedness
of the body and the motive, three freshness conditions, and positivity
of the body in the full grammar.  Positivity is the new part.
The mechanization characterizes the grammar by one equivalence per
polarity (\isn{sri\_tab.sgm\_pos\_iff},
\isn{sri\_tab.sgm\_neg\_iff}) that reads a term by its outermost
constructor: a term in which the recursion variable is not free; a
disjunction of two terms of the same polarity; a negation of a term
of the other polarity; a universal quantifier over a body of the
same polarity; and, for positivity only, the recursion variable
applied to a slot term and a rule-implication
$\ri{\kc k}{\vec s}{b}$ with $\kc k \in E$, with $\ar(\kc k)$ slots,
each a slot term, and with $b$ positive.  The equivalences turn the inductive definition into a
structural recursion on the term with five components computed
together (positive, negative, slot term, and the two polarities
under a binder; \isn{sri\_tab.sgm\_pnF},
\isn{sri\_tab.sgm\_pnF\_eq}), and a
structural recursion on codes with primitive recursive cases is
primitive recursive (\isn{sri\_tab\_re.sgm\_pnF\_enc},
\isn{sri\_tab\_re.n2pr\_sgf\_posI}).
The case of the rule-implication reads the membership coder and
$\ar^{\circ}$.  The rule itself is put into the bounded form of the
\rga development's three-premise rules: the eigenvariable $i$ is
found by a search bounded by the code of the context of the step
premise, since the hypothesis $v_i\NN$ is a member of that context
(\isn{sri\_tab\_re.sgm\_primrec\_gfix\_iff}, with its two directions
\isn{sri\_tab\_re.sgm\_primrec\_gfix\_sound} and
\isn{sri\_tab\_re.sgm\_primrec\_gfix\_complete}).

(3)~Parts~1 and~2.

\medskip
\noindent\textbf{\Cref{thm:pg}}
(\isn{sri\_tab\_rev.sgm\_gfix\_pg}, \isn{rga.sgd\_P0\_pg}).
\vp{classical}
\emph{At every coded table over a valued order package, the host
with the fixed-point rule is proof-grounded.  In particular the host
at the consolidated table $\Tc$ is proof-grounded.}

\paragraph{Proof.}
By \cref{lem:s4-pgiff}.  Its three hypotheses hold: the data form a
host (\isn{sri\_tab\_re.sgm\_gfix\_host}; the fixed-point rule is
monotone in the proof list and its conclusions are well-formed),
the step check is primitive recursive (\cref{lem:s4-step}), and the
package is valued.  The right-hand side of the equivalence is
soundness of the host with the fixed-point rule
(\isn{sri\_tab\_rev.sgm\_gfix\_sound}), which is \cref{thm:sound}:
the fixed-point rule satisfies its soundness obligation by
\cref{prop:app-fix}.

For the consolidated table, the mechanization proves a criterion
(\isn{rga.sgd\_tab\_re}): over an order package whose comparison
terms are closed and well-formed (the locale \isn{sri\_ord}), the
antecedent function of the consolidated table has two parameters, a
set of numbers and the comparison terms of the package, and the
table is coded when membership in the set and the code of the
comparison term, as a function of its index, are primitive
recursive.  The default version $\Tc$ meets both conditions
(\isn{rga.sgd\_A0\_pr}, \isn{rga.sgd\_P0\_pr}), and its package is
valued (\isn{rga.sc\_P0\_ordv}), so $\Tc$ is a coded table over a
valued order package (\isn{rga.sgd\_P0\_tab\_re},
\isn{rga.sgd\_P0\_tab\_rev}).

\paragraph{The form of the statement.}
The proof idea in the main text names the same two halves: the step
check, and the equivalence of Definition~\ref{def:pg} by
\cref{thm:sound} for one direction and \cref{thm:complete} for the
other.  In the mechanization the equivalence is condition (c), and
the theorem is proved through \cref{lem:s4-pgiff}.

\subsubsection{Enumerability and the gap}
\label{app:s4-re}

\paragraph{The halting family.}
For a number $x$ let $\sfourfam{x}$ be the closed term of \rga that
maps $y$ to the equation ``the run of program $x$ on input $x$ has
not halted within $y$ steps'' (\isn{rga.ofam}; the equation compares the
value of a primitive recursive function with $0$), and let
$\sfourH{x} \equiv \cA \cdot \sfourfam{x}$ (\isn{rga.ouniv}), the
sentence $\Hlt x$ of \cref{prop:re}.  Let $\sfourNH$ be the set of the
$x$ such that program $x$ does not halt on input $x$, the complement
of the diagonal halting set (\isn{diagK}).  Four facts about the
family are imported from the earlier developments and are not
transcribed.
\begin{itemize}
\item \isn{rga.ofam\_inst\_iff} (\rga): $\emptyset \rgad
  \sfourfam{x} \cdot \bar n$ if and only if the run has not halted
  within $n$ steps.
\item \isn{rga.rkr\_ofam\_inst\_refute}: if the run has halted within
  $n$ steps, then
  $\emptyset \rgad \neg(\sfourfam{x} \cdot \bar n)$.
\item \isn{rga.ofam\_ati\_premise} (the development of the
  system of the series that is omega-grounded and not proof-grounded): $\emptyset \rgad
  \forall y.\,(\sfourfam{x} \cdot y)\BB$.
\item \isn{not\_rens\_compl\_diagK}: the set $\sfourNH$ is not
  computably enumerable.
\end{itemize}
A derivation of \rga is a derivation of every host
(\isn{sri\_host.sri\_embed}).

\medskip
\noindent\textbf{\Cref{prop:re}, part~1}
(\isn{sri\_tab\_re.sgm\_gfix\_thms\_re}).
\vp{classical}
\emph{At a coded table, the set of the codes of the terms $c$ with
$\emptyset \hst{T} c$ is computably enumerable.}

\paragraph{Proof.}
The proof is stated for an arbitrary extra rule with a primitive
recursive detector (\isn{sri\_tab\_re.sgm\_entails\_re}) and
instantiated by \cref{lem:s4-step}(2)
(\isn{sri\_tab\_re.sgm\_gfix\_entails\_re}).  By
\cref{lem:s4-step}(1) the step check is primitive recursive
(\isn{sri\_tab\_re.sgm\_der\_pr}).  The generic development of proof
lists has a locale for step relations with a primitive recursive
check (\isn{prf\_derives\_primrec}), and in this locale an imported
fact (\isn{prf\_derives\_primrec.n2pr\_provesI}; not transcribed)
says that the predicate ``$y$ is the code of a valid proof list
whose last entry is the judgment with the code $z$'' is primitive
recursive.  The relation $\Gamma \vdash c$ on codes of
pairs is then the domain of a search over $y$, hence computably
enumerable in the sense of the development (\isn{renp}: the domain
of a partial function given by a primitive recursive step function).
The set of the theorems is the section of this relation at the empty
context: the composition with the primitive recursive map from the
code of $c$ to the code of the pair $(\emptyset, c)$
(\isn{sgm\_renp\_section}).  Part~1 uses no valued package and no
soundness; the locale \isn{sri\_tab\_re} has neither.

\begin{lem}[The gap, abstractly; \isn{rga.cert\_sem\_gap}]
\label{lem:s4-gap}
\vp{classical}
Let $\mathit{Tr}$ and $\mathit{Fa}$ be properties of terms, $D$ a
property of numbers, $u$ a family of terms and $N$ a set of numbers
such that:
\begin{enumerate}
\item if $\mathit{Fa}(\cA \cdot w)$, then
  $\mathit{Fa}(w \cdot \bar n)$ for some $n$;
\item if $\mathit{Fa}(u_x \cdot \bar n)$ for some $n$, then
  $x \notin N$;
\item if $\mathit{Tr}(\cA \cdot u_x)$, then $D(x)$;
\item if $D(x)$, then $x \in N$;
\item $D$ is computably enumerable, and $N$ is not.
\end{enumerate}
Then there is an $x \in N$ with neither
$\mathit{Tr}(\cA \cdot u_x)$ nor $\mathit{Fa}(\cA \cdot u_x)$.
\end{lem}

\paragraph{Proof.}
The lemma is a fact of the series' development on proof-grounded
semantics; its proof is short and is given.  Suppose that every
$x \in N$ has $\mathit{Tr}(\cA \cdot u_x)$ or
$\mathit{Fa}(\cA \cdot u_x)$.  In the first case $D(x)$ by
condition~3.  The second case does not occur: condition~1 gives an
$n$ with $\mathit{Fa}(u_x \cdot \bar n)$, and condition~2 gives
$x \notin N$.  So $N \subseteq D$, and $D \subseteq N$ by
condition~4.  Then $N = D$ is computably enumerable, against
condition~5.  The mechanized statement has one more parameter, a
property $\mathit{Cert}$ through which condition~3 is stated in two
halves; the instance below takes
$\mathit{Cert}(w)$ to be $\mathit{Tr}(\cA \cdot w)$.

\medskip
\noindent\textbf{\Cref{prop:re}, part~2}
(\isn{sri\_tab\_rev.sgm\_gfix\_halting\_undecided},
\isn{sri\_tab\_rev.sgm\_gfix\_no\_biv}; at $\Tc$,
\isn{rga.sgd\_P0\_halting\_undecided}, \isn{rga.sgd\_P0\_no\_biv}).
\vp{classical}
\emph{At a coded table $T$ over a valued order package there is an
$x \in \sfourNH$ such that neither $\emptyset \hst{T} \sfourH{x}$
nor $\emptyset \hst{T} \neg \sfourH{x}$, and at this $x$ not
$\emptyset \hst{T} \sfourH{x}\BB$.}

\paragraph{Proof.}
The argument is stated in the locale of a sound host with an
arbitrary extra rule, under the hypothesis that the set of the $x$
with $\emptyset \vdash \sfourH{x}$ is computably enumerable
(\isn{sri\_sound.sgm\_halting\_undecided\_re},
\isn{sri\_sound.sgm\_no\_biv\_re}).  At a coded table the hypothesis holds: the
set is a section of the computably enumerable relation of part~1
along the primitive recursive map $x \mapsto \sfourH{x}$
(\isn{rga.renp\_ent\_ouniv}, imported).  Soundness holds over a valued
package by \cref{thm:sound}.

Apply \cref{lem:s4-gap} with $\mathit{Tr}(c)$ the property
$\emptyset \vdash c$, with $\mathit{Fa}(c)$ the property
$\emptyset \vdash \neg c$, with $D(x)$ the property
$\emptyset \vdash \sfourH{x}$, with $u_x = \sfourfam{x}$ and
$N = \sfourNH$.
\begin{enumerate}
\item Condition~1 is the witness property, \cref{cor:props}(2).
\item Condition~2: let $\emptyset \vdash
  \neg(\sfourfam{x} \cdot \bar n)$ and suppose $x \in \sfourNH$.
  The run has not halted within $n$ steps, so
  $\emptyset \vdash \sfourfam{x} \cdot \bar n$ by
  \isn{rga.ofam\_inst\_iff} and the embedding of \rga.  The host is
  consistent in the form ``no term is derivable together with its
  negation'' (\isn{sri\_sound.sri\_no\_contra}, from
  \cref{thm:sound}); contradiction.
\item Condition~3 holds by the definition of $\sfourH{x}$.
\item Condition~4 (\isn{sri\_sound.sgm\_ouniv\_sound}): let
  $\emptyset \vdash \sfourH{x}$ and suppose the run halts within $n$
  steps.  Universal elimination at the numeral $\bar n$ gives
  $\emptyset \vdash \sfourfam{x} \cdot \bar n$, and
  \isn{rga.rkr\_ofam\_inst\_refute} with the embedding of \rga gives
  $\emptyset \vdash \neg(\sfourfam{x} \cdot \bar n)$;
  contradiction with consistency.
\item Condition~5 is the hypothesis and
  \isn{not\_rens\_compl\_diagK}.
\end{enumerate}
The lemma gives the $x$ of the first claim.  For the second claim,
the judgment $\sfourH{x}\BB$ is by definition the disjunction
$\sfourH{x} \vee \neg \sfourH{x}$.  If the host derived the
disjunction from no hypothesis, the disjunction property
(\cref{cor:props}(1)) would give one of the two disjuncts, against
the first claim.

The proof uses soundness in conditions~1, 2 and~4 of
\cref{lem:s4-gap} and, through the disjunction property
(\cref{cor:props}(1), which rests on soundness and completeness), in
the second claim.  The statement of part~2 in the main text names
two numbers $x$, as the mechanized facts do (two separate
statements); the proof of the second obtains its $x$ from the first,
so one $x$ serves both, and no single fact states the combined
form.

\medskip
\noindent\textbf{\Cref{prop:re}, part~3}
(\isn{sri\_tab\_rev.sgm\_gfix\_ati\_not\_admissible}; at $\Tc$,
\isn{rga.sgd\_P0\_ati\_not\_admissible}).
\vp{classical}
\emph{At a coded table $T$ over a valued order package, not for all
$\Gamma$ and $u$: if $\Gamma \hst{T} \forall y.\,(u \cdot y)\BB$,
then $\Gamma \hst{T} (\cA \cdot u)\BB$.}

\paragraph{Proof.}
Take the $x$ of part~2, the empty context and $u = \sfourfam{x}$.
The premise $\emptyset \vdash \forall y.\,(\sfourfam{x} \cdot y)\BB$
is the imported fact \isn{rga.ofam\_ati\_premise}, embedded into the
host.  The conclusion $\emptyset \vdash \sfourH{x}\BB$ is not
derivable by part~2 (\isn{sri\_sound.sgm\_ati\_not\_admissible\_re}).

\paragraph{The form of the statement.}
The main text states part~3 at every coded table over a valued
order package and names $\Tc$ as one such table, as the two
mechanized facts do.  The instance that the proof exhibits has the empty context and the term
$\sfourfam{x}$ at a number $x$ that part~2 provides; the number is
not computed.

\subsubsection{The scan criterion}
\label{app:s4-scan}

\paragraph{The scan.}
For a set $E$ of constants, a property $P$ of constants and a term
$t$, the \emph{scan} \isn{sri\_ok}~$E\,P\,t$ holds when every
constant of $E$ that occurs in $t$ has the property $P$.  The
definition is by recursion on the term: a variable passes; a term
with the operator $f$ and the arguments $\vec s$ passes when
$f \in E$ implies $P(f)$ and every $s_i$ passes.  Write
$\sfourok{r}{t}$ for the scan at the property ``the rank is below
$r$'', where ``below'' is the order of the natural numbers on the
ranks.

\begin{lem}[Two facts about the scan; \isn{rga.sri\_ok\_wftI},
\isn{rga.sri\_gd\_ok}]
\label{lem:s4-scan}
\vp{classical}
\begin{enumerate}
\item If every constant of $E$ has a code of at least $10$, then
  every term that is well-formed in \rga's language passes the scan,
  at every property $P$.
\item If $\sfourok{r}{t}$, then $t$ is guarded at the rank $r$, at
  every level and at all sets of bound and of marked variables:
  $\gdj{N}{M}{r,\beta}{t}$ for all $\beta$, $N$ and $M$.
\end{enumerate}
\end{lem}

\paragraph{Proof.}
(1)~By induction on the derivation of well-formedness.  The
operators of a term of \rga's language have codes below $10$, so no
operator of the term is in $E$.  (2)~By induction on the term.  A
variable is guarded by the clause for variables
(\isn{rga.gd\_var}).  A term with an operator is guarded by
the clause for operators (\isn{rga.gd\_opr}), whose premises are that the operator, if a constant
of $E$, has rank below $r$, and that the arguments are guarded; the
arguments are guarded by the induction hypothesis.  Part~2 is
\cref{lem:app-gd}(5) in the form that the criterion uses.

\medskip
\noindent\textbf{\Cref{prop:scan}} (\isn{rga.sri\_tab\_scanI}).
\vp{classical}
\emph{Let an order package be given whose comparison terms are
closed and well-formed in \rga's language; no further property of
the package is used.  Let $E$, $\ar$, $\lv$ and $\ante$ be such
that, for every $\kc k \in E$ and all lists $\vec t$ of the length
$\ar(\kc k)$:
(1)~the code of $\kc k$ is at least $10$;
(2)~$\sigma(\ante(\kc k, \vec t\,)) = \ante(\kc k, \sigma \vec t\,)$
for every substitution $\sigma$;
(3)~$\ante(\kc k, \vec t\,)$ is well-formed in the extended language
when every $t_i$ is;
(4)~if $\sfourok{\lv(\kc k)}{t_i}$ for every $i$, then
$\sfourok{\lv(\kc k)}{\ante(\kc k, \vec t\,)}$.
Then $(E, \ar, \lv, \ante)$ is a table over the package.}

\paragraph{Proof.}
The table conditions (Definition~\ref{def:table}) are the three
bookkeeping conditions, the guard condition and the accessibility
condition.  The bookkeeping conditions are hypotheses~1 to~3.  For
the other two, let $\kc k \in E$ and let $\vec n$ be numbers,
$\ar(\kc k)$ in number.  A numeral is well-formed in \rga's
language, so each $\bar n_i$ passes the scan by
\cref{lem:s4-scan}(1) and hypothesis~1, and hypothesis~4 gives
\[
  \sfourok{\lv(\kc k)}{\ante(\kc k, \vec{\bar n})} .
  \tag{$\ast$}
\]
The guard condition asks that the antecedent at numeral slots be
guarded at the rank $\lv(\kc k)$, at the level that the first slot
names (level $0$ for a constant of arity $0$), with no bound and no
marked variables.  By \cref{lem:s4-scan}(2), ($\ast$) gives the
guard judgment at every level.  The accessibility condition has
three alternatives for a constant of positive arity; the third
alternative is ($\ast$) itself: the antecedent at numeral slots
mentions no constant of the rank $\lv(\kc k)$ or above.

\paragraph{The form of the statement.}
Hypothesis~4 is stated for all lists of slots, as in the main text,
and the proof uses the hypothesis at lists of numerals only.  The
hypothesis on the package is the locale \isn{sri\_ord}; the main
text's ``it need not be valued'' means that the laws of the order
and the value fact of Definition~\ref{def:package} are not used.  The
sentence of the main text that the accessibility condition holds
``by the third alternative'' is exact.  Under the same hypotheses
the data also form the locale \isn{sri\_tab\_lv}
(\isn{rga.sri\_tab\_lvI}), which records hypothesis~4 for later use;
\S\ref{app:pf-strict} uses the form \isn{rga.sri\_host\_scanI},
which is the criterion followed by the passage from a table to its
host, for any extra rule that is monotone in the proof list and has
well-formed conclusions.

\subsubsection{What is not shown}
\label{app:s4-not}

\begin{itemize}
\item \Cref{thm:empty} compares \iga with the host at the empty
  bound list and with the fixed-point rule.  The equation of the
  step relations is not stated at other bound lists, and the
  section states no converse of the inclusion at a table that has
  constants.
\item \Cref{thm:pg} and parts~2 and~3 of \cref{prop:re} are stated
  at coded tables.  For a table that is not coded the mechanization
  states the gap under the explicit hypothesis that the set of the
  $x$ with $\emptyset \vdash \sfourH{x}$ is computably enumerable
  (the facts with the suffix \isn{\_re}), and no enumerability
  result.
\item Part~2 of \cref{prop:re} asserts the existence of a number
  $x$ and gives no such number: the proof is by contradiction with
  the fact that $\sfourNH$ is not computably enumerable.
\item The imported facts are cited and not proved here: the
  characterization of \iga's entailment by closure properties
  (\isn{gcalc\_gfix.gi\_embed}), the detector of \rga's rows and
  the proof-list check (\isn{rga.n2pr\_derives},
  \isn{prf\_derives\_primrec.n2pr\_provesI}), and the four facts
  about the halting family.
\item The enumerability of the truths of the evaluation (the
  sentence after \cref{prop:re};
  \isn{sri\_tab\_rev.sgm\_gfix\_truths\_re}) is cited and not proved
  here.
\item \Cref{prop:scan} is a sufficient criterion.  The section does
  not treat tables that qualify through the first or the second
  alternative of the accessibility condition; those are the subject
  of \S\ref{sec:acc}.
\end{itemize}

\subsection{The strictness control}
\label{app:pf-strict}

This section proves \cref{prop:strict}.  The proposition compares
two step relations at one table: the host, and the host with the
slot premises removed from rule (I).

\subsubsection{The copy of the rules}

The rules that the host adds to \rga are stated a second time in the
mechanization, outside the context that fixes a table, with the
constants, arities and antecedents, the extra rule and the bound
list as explicit parameters and with no order package and no rank
function (\isn{rga.sct\_derives}).  \vp{classical} At every host this
copy is the step relation of the host (\isn{sri\_host.sct\_rows\_eq}).
The \emph{non-strict copy} (\isn{rga.scs\_derives}) is the copy with one
row changed: its rule (I) (\isn{rga.scs\_IB}) is rule (I) without the
premises $\Gamma \vdash t_i\NN$.  The two rules differ in that one
group of premises and in nothing else.  The rows that the derivation
below uses are these.
\begin{center}
\small
\begin{tabular}{@{}lll@{}}
\toprule
name & rule & side conditions\\
\midrule
(hyp) & $c, \Gamma \vdash c$ & $c$ well-formed\\
(conv) & from $\Gamma \vdash c'$ infer $\Gamma \vdash c$ &
   $c$ reduces to $c'$ by one head step\\
(conv$^{-}$) & from $\Gamma \vdash c$ infer $\Gamma \vdash c'$ &
   $c$ reduces to $c'$ by one head step\\
(E) & from $\Gamma \vdash \ri{\kc k}{\vec t}{b}$ and
   $\Gamma \vdash \ante(\kc k, \vec t\,)$ infer $\Gamma \vdash b$ &
   $\kc k \in E$, arity, language guard\\
(I$^{\circ}$) & from $\ante(\kc k, \vec t\,), \Gamma \vdash b$ infer
   $\Gamma \vdash \ri{\kc k}{\vec t}{b}$ &
   $\kc k \in E$, arity, language guard\\
\bottomrule
\end{tabular}
\end{center}
(I$^{\circ}$) is the changed row.  Both copies are taken with no
extra rule and the empty bound list.

\subsubsection{The table}

The data are: the numeral package (the comparison term $\ltn$ and
the order of the numbers); one constant $\kc c$, with the code $10$,
of arity $1$ and rank $0$; and $\ante(\kc c, t) = t$
(\isn{rga.scs\_ante}).

\begin{lem}[\isn{rga.scs\_host}, \isn{rga.scs\_tab}, \isn{rga.scs\_sound},
\isn{rga.scs\_consistent}, \isn{rga.scs\_strict\_consistent}]
\label{lem:app-scs-tab}
\vp{classical}
These data form a table.  The host at the table with no extra rule
is sound and does not derive $0 = 1$ from no hypothesis, and neither
does the copy with the slot premises.
\end{lem}

\paragraph{Proof.}
The mechanized proof uses a sufficient criterion for tables
(\isn{rga.sri\_host\_scanI}): the bookkeeping conditions, and the
\emph{scan condition} that an antecedent at slots that mention only
constants of rank below the rank of its constant mentions only such
constants.  The criterion yields the guard condition by
\cref{lem:app-gd}(5), because numerals mention no constant, and
yields the accessibility condition through its third alternative.
Here the bookkeeping conditions hold because the code $10$ lies
above \rga's operator codes and because the antecedent is the slot:
$\sigma(\ante(\kc c, t)) = \sigma t = \ante(\kc c, \sigma t)$, and
the antecedent is well-formed when the slot is.  The scan condition
holds for the same reason: the antecedent mentions the constants
that the slot mentions.  The numeral package is valued, and the
empty extra rule satisfies its soundness obligation vacuously, so
\cref{thm:sound} applies (\isn{rga.sri\_sound\_noX}) and gives soundness
and consistency.  The copy with the slot premises is the step
relation of this host.

\subsubsection{The derivation}

Let $F \equiv \lambda z.\,\ri{\kc c}{z}{0 = 1}$
(\isn{sri\_host.sri\_cbody}), let $Y \equiv \fix\,F$ (\isn{sri\_host.sri\_cfix}) and
$C \equiv \ri{\kc c}{Y}{0 = 1}$.  The term $Y$ reduces by one head
step to $F \cdot Y$ (\isn{sri\_host.sri\_cfix\_step1}), and $F \cdot Y$ by one
head step to $C$ (\isn{sri\_host.sri\_cfix\_step2}).  The terms $Y$ and $C$
are well-formed in the extended language.  Since
$\ante(\kc c, Y) = Y$, the antecedent of $C$ is $Y$ itself.

\medskip
\noindent\textbf{\Cref{prop:strict}, part~2} (\isn{rga.scs\_curry}).
\vp{derived, in the non-strict copy at this table}
\emph{The following list of eight judgments is a valid proof list of
the non-strict copy, and its last entry is
$\emptyset \vdash 0 = 1$.}
\begin{center}
\small
\begin{tabular}{@{}rlll@{}}
\toprule
 & judgment & rule & from\\
\midrule
1 & $Y \vdash Y$ & (hyp) & \\
2 & $Y \vdash F \cdot Y$ & (conv$^{-}$), $Y$ to $F \cdot Y$ & 1\\
3 & $Y \vdash C$ & (conv$^{-}$), $F \cdot Y$ to $C$ & 2\\
4 & $Y \vdash 0 = 1$ & (E) at the slot $Y$ & 3 and 1\\
5 & $\emptyset \vdash C$ & (I$^{\circ}$) at the slot $Y$ & 4\\
6 & $\emptyset \vdash F \cdot Y$ & (conv), $F \cdot Y$ to $C$ & 5\\
7 & $\emptyset \vdash Y$ & (conv), $Y$ to $F \cdot Y$ & 6\\
8 & $\emptyset \vdash 0 = 1$ & (E) at the slot $Y$ & 5 and 7\\
\bottomrule
\end{tabular}
\end{center}

\paragraph{Proof.}
Each line is checked against its row.  In lines~4 and~8 the second
premise of (E) is the antecedent $\ante(\kc c, Y) = Y$, which is
line~1 and line~7.  In line~5 the context $Y$ of line~4 is
$\ante(\kc c, Y), \emptyset$, and (I$^{\circ}$) discharges the
antecedent.  Line~5 is the only line that is not a step of the host:
rule (I) has the further premise $\emptyset \vdash Y\NN$.  The
derivation uses no substitution rule and no reduction inside the
consequent $0 = 1$; the fixed point sits in the slot.  The ``eight
steps'' of the proposition are the eight entries of the list.

\subsubsection{The companion facts}

\begin{lem}[\isn{sri\_host.sri\_cfix\_no\_value}]
\label{lem:app-noval}
\vp{classical}
At every table with a constant $\kc c$ of arity $1$, for all $L$ and
$K$, the term $Y$ has no value in the evaluation with the parameters
$L, K$.
\end{lem}

\paragraph{Proof.}
By induction on the step index, for all values.  $Y = \fix\,F$ is an
application of a $\lambda$-term, so a value of $Y$ at the index $s$
comes by (V3) from the same value of $F \cdot Y$ at a smaller index,
and that value by (V3) from the same value of
$C = \kc c \cdot Y \cdot (0 = 1)$ at a smaller index.  The head of
$\kc c \cdot Y$ can only be $\hds{\kc c}{Y}$, so the value of $C$
comes by (V6), whose premises give the slot $Y$ a value at a smaller
index, contrary to the induction hypothesis.  This proof is the one
place in the appendix that inducts on the step index.

\begin{cor}[\isn{rga.scs\_Y\_not\_N}, \isn{rga.scs\_C\_not\_derivable},
\isn{rga.scs\_conditional}]
\label{cor:app-companions}
At the table of this section, for the host with no extra rule:
\begin{enumerate}
\item \vp{classical}$\emptyset \nvdash Y\NN$.
\item \vp{classical}$\emptyset \nvdash C$.
\item \vp{derived, in the host}$Y\NN \vdash 0 = 1$.
\end{enumerate}
\end{cor}

\paragraph{Proof.}
1.  If $Y\NN$ were derivable, soundness
(\cref{lem:app-scs-tab}) would make $Y\NN$ true, and $Y$ would have
a value by \cref{lem:app-compl}(7), contrary to
\cref{lem:app-noval}.  2.  If $C$ were derivable, $C$ would be true,
and reading (V6) backward would give its slot $Y$ a value.  3.  The
eight lines above with $Y\NN$ added to every context form a valid
proof list of the host (\isn{sri\_host0.sri\_cfix\_conditional}): line~5 is now
an instance of rule (I), whose slot premise $Y\NN \vdash Y\NN$ is an
instance of (hyp).

\subsubsection{What is not shown}

The control concerns this table only: the mechanization states the
derivation at this table (\isn{rga.scs\_curry}), and its one general
fact about the copy without slot premises is that every step of the
copy with them is one of its steps
(\isn{rga.scs\_derives\_of\_sct}).  Part~1
of \cref{cor:app-companions} says why the host is not affected: the
slot premise of line~5 is not derivable from no hypothesis.

\subsection{The controls of the hypotheses of soundness}
\label{app:pf-ctl}

This section proves \cref{thm:controls}.  Each of its three parts
gives data that meet every hypothesis of \cref{thm:sound} but one,
and a derivation of $0 = 1$ from no hypothesis.  For each part the
section states the data, proves which hypothesis fails and which
hold, as far as the mechanization states this, and gives the
derivation as a list of numbered lines.  The names of this section
and of \S\ref{app:pf-indrule} that begin with \isn{sca\_lt\_},
\isn{sgsiB\_} and \isn{sgsi\_}, when they carry no qualifier, and
\isn{sca\_not\_wf} are declared at the top level.

\subsubsection{The rules that the derivations use}
\label{app:pf-ctl-rows}

The derivations are carried out in the copy of the rules of
\S\ref{app:pf-strict} (\isn{rga.sct\_derives}), with its rule (I)
unchanged: the copy has the constants, the arities, the antecedents,
the extra rule and the bound list as parameters and has no order
package and no rank function, so it is defined for data that form no
table.  \vp{classical} At every host the copy is the step relation
of the host (\isn{sri\_host.sct\_rows\_eq}).  In this section the
copy is taken with no extra rule and the empty bound list; these are
the ``bare rules'' of \cref{thm:controls}.  The rows used are (hyp)
and (E) of the table in \S\ref{app:pf-strict}, the rows of \rga, and
rule (I) with its slot premises:
\begin{center}
\small
\begin{tabular}{@{}lll@{}}
\toprule
name & rule & side conditions\\
\midrule
(I) & from $\ante(\kc k, \vec t\,), \Gamma \vdash b$ and
   $\Gamma \vdash t_i\NN$ for every slot infer
   $\Gamma \vdash \ri{\kc k}{\vec t}{b}$ &
   $\kc k \in E$, arity, language guard\\
\bottomrule
\end{tabular}
\end{center}
The derived rules of \rga that occur are named where they occur:
the instance of a universal at a number (\isn{ir\_univE}), the
introduction of a universal (\isn{wpI\_all}), case distinction on a
disjunction (\isn{ir\_disjE1}), the two introductions of a
disjunction, explosion (\isn{ir\_negE}: from $\neg a$ and $a$ infer
any well-formed $c$), cut (\isn{ir\_cut}), the decision of an
equation between numbers (\isn{ir\_eqTI} with \isn{ir\_boolE}: from
$a\NN$ and $b\NN$ infer $(a = b) \vee \neg(a = b)$), and the
successor rules (\isn{ir\_suc\_TI}, \isn{ir\_suc\_ne0},
\isn{ir\_suc\_eqE}, \isn{ir\_suc\_neI}).  A few further rules are
named at their one use.  The introduction of a
universal has the following form, which the proofs below use
without repeating it: to derive $\Gamma \vdash \forall y.\,b(y)$ at
a well-formed $\Gamma$, derive $\Theta \vdash b(j)$ for every
well-formed context $\Theta$ that derives what $\Gamma$ derives and
every term $j$ with $\Theta \vdash j\NN$.

\subsubsection{Part 1: the guard condition}
\label{app:pf-ctl-gd}

\paragraph{The data.}
The numeral package; one constant $\kc c$, with the code $10$, of
arity $1$ and rank $0$; and
$\ante(\kc c, t) = \ri{\kc c}{t}{0 = 1}$ (\isn{rga.sct\_ante\_def}):
the antecedent of the rule-implication at the slot $t$ is that
rule-implication.  Let $C \equiv \ri{\kc c}{0}{0 = 1}$, so that
$\ante(\kc c, 0) = C$.

\begin{lem}[\isn{rga.sct\_not\_gd}, \isn{rga.sct\_other\_conds},
\isn{rga.sri\_ord\_num}, \isn{rga.sri\_ordv\_num},
\isn{rga.sct\_not\_tab}]
\label{lem:app-sct-conds}
\vp{classical}
\begin{enumerate}
\item The antecedent at the numeral slot $\bar 0$ is not guarded at
  the rank $0$ and the level $0$: the judgment
  $\gdj{\emptyset}{\emptyset}{0,0}{\ri{\kc c}{\bar 0}{0 = 1}}$ does
  not hold.
\item The other conditions of \cref{def:table} hold: the code of the
  constant lies above \rga's operator codes, the antecedent commutes
  with substitution, the antecedent is well-formed when its slot is,
  and the accessibility condition holds by its first alternative.
  The comparison term of the numeral package is closed and
  well-formed, and the numeral package is valued.
\item The data form no table.
\end{enumerate}
\end{lem}

\paragraph{Proof.}
1.  The antecedent is the term
$(\kc c \cdot \bar 0) \cdot (0 = 1)$, an application.  By \cref{lem:app-gd}(1) a guard judgment at an application holds by one of four cases.  At the outer application, whose argument $0 = 1$ is no numeral and whose function part $\kc c \cdot \bar 0$ is neither $\cA$, nor a $\lambda$-term, nor a constant, only the componentwise case fits; it asks that $\kc c \cdot \bar 0$ is guarded.  At $\kc c \cdot \bar 0$ the universal and the instance cases do not fit.  The case (\textsc{self}) fits and asks the slot level $0$ to lie below the level $0$ in the order of the rank, which is irreflexive.  The componentwise case asks that the constant $\kc c$ alone is guarded at the rank $0$, and by \cref{lem:app-gd}(4) its rank then lies below $0$, which no number does.
2.  The four conditions are checked by unfolding the definition of
the antecedent: substitution acts on the slot, the antecedent has
the slot as its only variable part, and the order of the numbers is
well-founded.  The two statements about the numeral package are the
facts \isn{rga.sri\_ord\_num} and \isn{rga.sri\_ordv\_num}.  3.  A
table has guarded antecedents at numeral slots, at the level of the
first slot; at the slot $\bar 0$ this is the judgment that part~1
refutes.

\medskip
The statement of \cref{thm:controls} that every table condition but
the guard condition holds is the conjunction of
\isn{rga.sct\_other\_conds} with \isn{rga.sri\_ord\_num}; no single
mechanized fact states it.

\medskip
\noindent\textbf{\Cref{thm:controls}, part~1}
(\isn{rga.sct\_gd\_curry}).
\vp{derived, in the copy at these data}
\emph{The following list of five judgments is a valid proof list of
the copy, and its last entry is $\emptyset \vdash 0 = 1$.}
\begin{center}
\small
\begin{tabular}{@{}rlll@{}}
\toprule
 & judgment & rule & from\\
\midrule
1 & $C \vdash C$ & (hyp) & \\
2 & $C \vdash 0 = 1$ & (E) at the slot $0$ & 1 and 1\\
3 & $\emptyset \vdash 0\NN$ & \rga's row for zero & \\
4 & $\emptyset \vdash C$ & (I) at the slot $0$ & 2 and 3\\
5 & $\emptyset \vdash 0 = 1$ & (E) at the slot $0$ & 4 and 4\\
\bottomrule
\end{tabular}
\end{center}

\paragraph{Proof.}
Each line is checked against its row.  The second premise of (E) at
the slot $0$ is the antecedent $\ante(\kc c, 0)$, which is $C$
itself, so in lines~2 and~5 one judgment serves as both premises.
In line~4 the context $C$ of line~2 is $\ante(\kc c, 0), \emptyset$;
rule (I) discharges it, and its slot premise is line~3.  The slot is
a numeral, so every premise of rule (I) holds: the derivation is
Curry's argument~\eqref{eq:curry} with the self-reference placed in
the table and not in the slot.  The ``five steps'' of the theorem
are the five entries, of which line~3 is a row of \rga.

\paragraph{Companion facts.}
\vp{classical} If these data were a table over the numeral package, its host with no extra rule would derive $0 = 1$ from no hypothesis, since that host's step relation is the copy (\isn{rga.sct\_host\_curry}).  A check that runs with the build
(theory \isn{SCT\_Check}) compares the copy with the step relation
of the host rule for rule, and confirms that the derivation rests on
the rows (hyp), (E), (I) and \rga's row for zero and on no fact
about a host or an evaluation.  The control concerns these data
only.

\subsubsection{Part 2: the accessibility condition}
\label{app:pf-ctl-acc}

\paragraph{The order package.}
Let $a \prec b$ hold when $b \neq 0$ and either $a = 0$ or $b < a$
(\isn{sca\_lt\_def}): zero lies below every positive number, and
the positive numbers are in reverse order.  The same relation is
used at every rank.  The comparison term is
\[
  Q \;\equiv\; \lambda a.\,\lambda b.\ \neg(b = 0) \wedge
     \bigl((a = 0) \vee \neg(a \dotminus b = 0)\bigr)
\]
(\isn{rga.sca\_Q\_def}, \isn{rga.sca\_B\_def}), where $\dotminus$
is truncated subtraction and the conjunction is the one defined from
negation and disjunction.  $Q$ is closed and well-formed, and
$Q \cdot a \cdot b$ reduces by two head steps to the displayed body
at $a$ and $b$ (\isn{rga.sca\_Q\_step1}, \isn{rga.sca\_Q\_step2}).
Below, $Q(a,b)$ stands for $Q \cdot a \cdot b$.

\begin{lem}[\isn{rga.sca\_ordv}, \isn{sca\_not\_wf}]
\label{lem:app-sca-ord}
\vp{classical}
The relation $\prec$ with the comparison term $Q$ at every rank is a
valued order package.  The relation $\prec$ is not well-founded:
$n + 2 \prec n + 1$ for every $n$.
\end{lem}

\paragraph{Proof.}
The laws of an order package (\cref{def:package}) hold by unfolding
the definition of $\prec$ and arithmetic on the numbers
(\isn{sca\_lt\_irrefl}, \isn{sca\_lt\_trans},
\isn{sca\_lt\_ntrans}, \isn{sca\_lt\_zero}).  For the value
condition (\isn{rga.sca\_Q\_wosr}): $Q(\bar a, \bar b)$ reduces by
the two head steps to the body at the numerals, and the body is
evaluated by the clauses of \rga's evaluation for equality,
negation and disjunction and by the value of truncated subtraction
at numerals; the result is the truth value of
``$b \neq 0$ and ($a = 0$ or $a - b \neq 0$)'', which is $a \prec b$,
since $a - b \neq 0$ in the truncated sense says $b < a$.  The
descending sequence is $1, 2, 3, \ldots$: both $n+1$ and $n+2$ are
positive and $n + 1 < n + 2$.

\paragraph{The table data.}
One constant $\kc c$, with the code $10$, of arity $1$ and rank
$0$.  Write $Y(t) \equiv \ri{\kc c}{t}{0 = 1}$.  The antecedent is
\[
  \ante(\kc c, t) \;=\; A(t) \;\equiv\;
  \forall y.\ \neg Q(y, t) \;\vee\; \bigl((y = 0) \vee Y(y)\bigr)
\]
(\isn{rga.sca\_body\_def}, \isn{rga.sca\_ante\_def}): ``every
positive $y$ below $t$ in the order $\prec$ satisfies $Y$''.  This
is the antecedent of~\eqref{eq:yablo}.

\begin{lem}[\isn{rga.sca\_gd}, \isn{rga.sca\_other\_conds},
\isn{rga.sca\_not\_acc}, \isn{rga.sca\_tab\_iff\_wf},
\isn{rga.sca\_not\_tab}]
\label{lem:app-sca-conds}
\vp{classical}
\begin{enumerate}
\item For every level relation and every level $\beta$, the
  antecedent $A(\bar\beta)$ is guarded at the rank $0$ and the level
  $\beta$.
\item With the comparison term $Q$, the conditions of
  \cref{def:table} other than the accessibility condition hold at
  every level relation: the comparison term is closed and
  well-formed, the code of the constant lies above \rga's operator
  codes, the antecedent commutes with substitution and is
  well-formed when its slot is, and the guard condition holds.
\item At the relation $\prec$ none of the three alternatives of the
  accessibility condition holds.
\item With the comparison term $Q$, the data form a table at a level
  relation exactly when that relation at the rank $0$ is
  well-founded.  At $\prec$ they form no table.
\end{enumerate}
\end{lem}

\paragraph{Proof.}
1.  The derivation of the guard judgment follows the shape of
$A(\bar\beta)$.  (\textsc{all}) binds $y$.  At the first disjunct
(\textsc{lt}) applies to the literal $\neg Q(y, \bar\beta)$ and
marks $y$; this rule has no premise about the level relation, which
is why the lemma holds at every level relation.  The disjunct $y = 0$ is a term of \rga with no constant from $E$ and is guarded by \cref{lem:app-gd}(5); its disjunction with $Y(y)$ is guarded by (\textsc{op}).  In $Y(y) = \kc c \cdot y \cdot (0 = 1)$ the
application $\kc c \cdot y$ is guarded by (\textsc{self}) at the
marked variable $y$, and the application to $0 = 1$ componentwise.
2.  By unfolding: substitution acts on the slot only, at every
substitution and every slot term (\isn{rga.sca\_ante\_subf}), and the
antecedent is well-formed when the slot is (\isn{rga.sca\_ante\_W}); the
guard condition is part~1.  3.  The first alternative asks that the
order of the rank is well-founded, against
\cref{lem:app-sca-ord}.  The second asks that the antecedent is a
conjunction of an accessibility atom at the slot with a further
formula; the antecedent at the slot $0$ is a universal
(\isn{rga.sca\_not\_acc\_ii}).  The third asks that the antecedent at
numeral slots mentions only constants of rank below the rank of its
constant; the antecedent at the slot $\bar 0$ mentions $\kc c$, of
rank $0$ (\isn{rga.sca\_not\_acc\_iii}).  4.  If the relation at the
rank $0$ is well-founded, the first alternative holds and part~2
gives the rest.  Conversely the second and third alternatives fail
as in part~3, whose arguments do not depend on the relation, so a
table has the first.  The last sentence follows with
\cref{lem:app-sca-ord}; its proof uses no evaluation and no
derivation.

\paragraph{Two arithmetic lemmas.}
The derivation uses two facts about $Q$, both derivations in \rga.

\begin{lem}[\isn{rga.sca\_R1}, \isn{rga.sca\_R2}; at host terms
\isn{sri\_host.sca\_R1\_host}, \isn{sri\_host.sca\_R2\_host}]
\label{lem:app-sca-arith}
\vp{derived, in \rga}
\begin{enumerate}
\item $t\NN,\ \neg(t = 0) \vdash Q(S\,t, t)$.
\item $y\NN,\ t\NN,\ \neg(t = 0),\ \neg Q(y, t) \vdash
  \neg Q(y, S\,t)$.
\end{enumerate}
\vp{classical; admissible rules of every host} Both hold with any terms of
the extended language for $y$ and $t$, in every context
that derives the hypotheses.
\end{lem}

\paragraph{Proof.}
1.  $S\,t \dotminus t = S\,0$ is derivable from $t\NN$
(\isn{rga.ir\_gapSub\_suc\_self}), and $S\,0$ is not $0$; with the
hypothesis $\neg(t = 0)$ this gives the body of $Q$ at $S\,t$ and
$t$ by its second disjunct, and two steps of (conv) give
$Q(S\,t, t)$.  2.  Two steps of the conversion rule for negations
(\isn{ir\_conv\_negE}) turn $\neg Q(y,t)$ into the negation of the
body; since the conjunction is $\neg(\neg a \vee \neg b)$, the
elimination of the double negation (\isn{ir\_dnegE}) gives the
disjunction of
$\neg\neg(t = 0)$ and
$\neg\bigl((y = 0) \vee \neg(y \dotminus t = 0)\bigr)$.  The first
case contradicts the hypothesis $\neg(t = 0)$.  In the second case
$y \neq 0$ and $y \dotminus t = 0$, so
$y \dotminus S\,t$, the predecessor of $y \dotminus t$
(\isn{rga.ir\_gapSub\_suc}), is $0$ as well (\isn{rga.ir\_predR\_zero}), and
the second conjunct of the body at $y$ and $S\,t$ is refuted; two
conversion steps give $\neg Q(y, S\,t)$.  The
statement is false without the hypothesis $\neg(t = 0)$: $0$ is not
below $0$ and is below $1$.  The mechanized lemmas are stated at
variables.  They pass to a host by the embedding of \rga
(\isn{sri\_host.sri\_embed}), to arbitrary well-formed terms by the host's
substitution rule, and to a context that derives the hypotheses by
cuts (\isn{gcalc\_sig.sca\_cut\_all}); this passage is bookkeeping.

\paragraph{The derivation.}
The mechanization derives $0 = 1$ in a locale of hosts with the
empty bound list whose table has a constant with the code $10$, the
arity $1$ and the antecedent $A$, and no assumption about the order
package or the rank function (the generic lemmas
\isn{sri\_host0.sca\_Ypos}, \isn{sri\_host0.sca\_host\_bot}).  The
derivation is then moved to the copy.  The two statements follow in
the generic form.

\begin{lem}[\isn{sri\_host0.sca\_Ypos}]
\label{lem:app-sca-ypos}
\vp{classical; an admissible rule of a host with these data}
Let $\Delta$ be a well-formed context with $\Delta \vdash t\NN$ and
$\Delta \vdash \neg(t = 0)$.  Then $\Delta \vdash Y(t)$.
\end{lem}

\paragraph{Proof.}
Let $D$ be the context $A(t), \Delta$.
\begin{center}
\small
\begin{tabular}{@{}rlll@{}}
\toprule
 & judgment & rule & from\\
\midrule
1 & $D \vdash A(t)$ & (hyp) & \\
2 & $D \vdash t\NN$ and $D \vdash \neg(t = 0)$ & weakening &
    the assumptions\\
3 & $D \vdash (S\,t)\NN$ & successor & 2\\
4 & $D \vdash \neg Q(S\,t, t) \vee \bigl((S\,t = 0) \vee
    Y(S\,t)\bigr)$ & instance at $S\,t$ & 1 and 3\\
5 & $D \vdash Q(S\,t, t)$ & \cref{lem:app-sca-arith}(1) & 2\\
6 & $D \vdash \neg(S\,t = 0)$ & \isn{ir\_suc\_ne0} & 2\\
7 & $D \vdash Y(S\,t)$ & cases on 4 & 4, 5, 6\\
8 & $D \vdash A(S\,t)$ & universal introduction & 1, 2\\
9 & $D \vdash 0 = 1$ & (E) at the slot $S\,t$ & 7 and 8\\
10 & $\Delta \vdash Y(t)$ & (I) at the slot $t$ &
    9 and $\Delta \vdash t\NN$\\
\bottomrule
\end{tabular}
\end{center}
In line~7 the first case of line~4 contradicts line~5 and the case
$S\,t = 0$ contradicts line~6; explosion gives $Y(S\,t)$ in both,
and the third case is the claim.  For line~8 let $\Theta$ be a
well-formed context that derives what $D$ derives, with
$\Theta \vdash j\NN$.  The instance of line~1 at $j$ is
$\Theta \vdash \neg Q(j, t) \vee \bigl((j = 0) \vee Y(j)\bigr)$.  In
the case $\neg Q(j,t)$, \cref{lem:app-sca-arith}(2) with line~2
gives $\neg Q(j, S\,t)$, the first disjunct of the instance of
$A(S\,t)$ at $j$; in the other case the hypothesis is its second
disjunct.  In line~9 the antecedent of $Y(S\,t)$ is $A(S\,t)$.  In
line~10 the context $D$ of line~9 is $\ante(\kc c, t), \Delta$.
The derivation has one step of (E), at the slot $S\,t$, and one step
of (I), at the slot $t$.

\medskip
\noindent\textbf{\Cref{thm:controls}, part~2}
(\isn{sri\_host0.sca\_host\_bot}; in the copy
\isn{rga.sca\_yablo}).
\vp{derived, in a host with these data, and in the copy at these data}
\emph{The following four judgments are derivable.}
\begin{center}
\small
\begin{tabular}{@{}rlll@{}}
\toprule
 & judgment & rule & from\\
\midrule
1 & $\emptyset \vdash A(1)$ & universal introduction &
    \cref{lem:app-sca-ypos}\\
2 & $\emptyset \vdash \neg(1 = 0)$ & \isn{ir\_suc\_ne0} at $0$ & \\
3 & $\emptyset \vdash Y(1)$ & \cref{lem:app-sca-ypos} at $t = 1$ &
    2\\
4 & $\emptyset \vdash 0 = 1$ & (E) at the slot $1$ & 3 and 1\\
\bottomrule
\end{tabular}
\end{center}

\paragraph{Proof.}
For line~1 let $\Theta$ be well-formed with $\Theta \vdash j\NN$.
The equation $j = 0$ is decided.  If $j = 0$, the instance
$\neg Q(j, 1) \vee \bigl((j = 0) \vee Y(j)\bigr)$ holds by its
middle disjunct.  If $\neg(j = 0)$, \cref{lem:app-sca-ypos} at the
context $\neg(j = 0), \Theta$ and the term $j$ gives $Y(j)$, the
last disjunct.  The literal $\neg Q(j, 1)$ is not used: every
positive number satisfies $Y$, whatever lies below it.  Line~3 is
the lemma at the empty context, with $1\NN$ a row of \rga.  In
line~4 the antecedent of $Y(1)$ is $A(1)$.

The mechanized derivation uses no induction, in the host or in HOL:
the lemma is applied at an arbitrary positive term.  It has the
shape of Yablo's argument, in which every sentence of a sequence
speaks of the later ones: $Y(t)$ is derived from the instance of its
antecedent at the next position $S\,t$.

For the copy: the same data with the order of the numbers as the
reading of $Q$ form a table (\cref{lem:app-sca-aux} below), so a
host with these data exists (\isn{rga.sca\_aux\_host}); the generic
derivation holds in it, and its step relation is the copy
(\isn{sri\_host.sct\_rows\_eq}).  The copy has no order package as a
parameter, so the derivation in the copy is a derivation at the data
of this part.  This gives \isn{rga.sca\_yablo}.

\paragraph{Companion facts.}
\vp{classical} Every host with no extra rule whose table has this one constant, arity and antecedent derives $0 = 1$ from no hypothesis, at any order package and any rank function (\isn{rga.sca\_host\_yablo}); by the generic form \isn{sri\_host0.sca\_host\_bot} the same holds at every host with the empty bound list whose table has a constant with these data.  Hence, by
\cref{thm:sound}, at every valued order package no rank function
makes these data a table (\isn{rga.sca\_not\_tab\_sound}).  The
check theory \isn{SCA\_Check} confirms with the build that the
derivation \isn{rga.sca\_yablo} rests on the two rules, the
universal rules and the arithmetic lemmas and on no soundness,
consistency or evaluation fact, and that \isn{rga.sca\_not\_tab}
rests on no consistency theorem and no derivation.  The mechanization
does not show that the accessibility condition is used by
consistency in general: the control is one set of data.

\subsubsection{Part 3: the valued package}
\label{app:pf-ctl-val}

\paragraph{The data.}
The table data of part~2, with the constant, the arity, the rank,
the antecedent and the comparison term $Q$ unchanged, and with the
order $<$ of the numbers as the reading of $Q$ at every rank.

\begin{lem}[\isn{rga.sca\_aux\_tab}, \isn{rga.sca\_aux\_bot},
\isn{rga.sca\_aux\_not\_ordv}]
\label{lem:app-sca-aux}
\begin{enumerate}
\item \vp{classical} These data form a table.
\item \vp{derived, in the host at this table} The host with no extra
  rule derives $0 = 1$ from no hypothesis.
\item \vp{classical} The package with the reading $<$ and the
  comparison term $Q$ is not valued.
\end{enumerate}
\end{lem}

\paragraph{Proof.}
1.  By \cref{lem:app-sca-conds}(4): the order of the numbers is
well-founded.  The accessibility condition holds by its first
alternative.  2.  The derivation of part~2 in its generic form
(\isn{sri\_host0.sca\_host\_bot}) holds in this host: the generic
lemmas assume the constant, the arity and the antecedent and nothing
about the reading.  3.  If the package were valued, \cref{thm:sound}
would apply to the host at the table of item~1 (\isn{rga.sri\_sound\_noX},
\isn{sri\_sound.sri\_consistent}) and $0 = 1$ would not be derivable, against
part~2.

\medskip
Part~3 of the lemma is obtained through the soundness theorem and
not by evaluating $Q$.  \vp{classical} That $Q$ does not compute the order of the numbers is also visible directly: by the value fact of \cref{lem:app-sca-ord} the term $Q(\bar 2, \bar 1)$ has the value true, while $2 < 1$ is false, and the evaluation gives a term at most one value; the mechanization does not state this computation as a separate fact about the package.  \Cref{thm:controls} says that the derivations
are in the bare rules; for part~3 the mechanized derivation is in
the host of the auxiliary table, whose step relation is the copy at
these data.

\subsubsection{What is not shown}

Each control is one set of data.  No statement of this section says
that a hypothesis of \cref{thm:sound} is used at every table, and
none concerns a host over the order package of part~2: by
\cref{lem:app-sca-conds}(4) there is no table with that package and
these data, and the derivation of part~2 is carried out in the copy
and in the host of the auxiliary table of part~3.

\subsection{The parity table: the table of a literature example}
\label{app:pf-lit}

This section proves the statements of \S\ref{sec:tables},
\S\ref{sec:indrule} and \S\ref{sec:related} about the parity table,
the table that transcribes the inductive clause of the counterexample
of~\cite{guermond25ground}; part~1 of \cref{prop:indrule} is
\cref{lem:app-sgst-tab}.  The section says nothing about the
logic of that paper; it treats the table.

\subsubsection{The table}

The numeral package; one constant $\kc c$, with the code $10$, of
arity $1$ and rank $0$.  Write $F(t) \equiv \ri{\kc c}{t}{0 = 1}$.
The antecedent is
\[
  \ante(\kc c, t) \;=\; A(t) \;\equiv\;
  \forall y.\ \neg(y \ltn t) \;\vee\;
  \bigl(\neg(S\,y = t) \vee F(y)\bigr)
\]
(\isn{rga.sgst\_body\_def}, \isn{rga.sgst\_ante\_def}).  Two hosts
at this table occur: the host with no extra rule, and the host with
the fixed-point rule of \S\ref{sec:gfix}.

\begin{lem}[\isn{rga.sgst\_gd}, \isn{rga.sgst\_tab},
\isn{rga.sgst\_sound}, \isn{rga.sgst\_consistent},
\isn{rga.sgst\_sound\_gfix}, \isn{rga.sgst\_consistent\_gfix}]
\label{lem:app-sgst-tab}
\vp{classical}
These data form a table over the numeral package.  Both hosts at the
table are sound, and neither derives $0 = 1$ from no hypothesis.
\end{lem}

\paragraph{Proof.}
The mechanized proof uses the criterion for tables over the numeral
package (\isn{rga.sri\_tab\_numI}): the code condition, the two
bookkeeping conditions on the antecedent, and the guard condition at
numeral slots; the accessibility condition holds by its first
alternative, since the order of the numbers is well-founded.  The
code is $10$.  Substitution acts on the slot only
(\isn{rga.sgst\_ante\_subf}), and the antecedent is well-formed when the
slot is (\isn{rga.sgst\_ante\_W}).  The guard judgment for $A(\bar\beta)$
at the rank $0$ and the level $\beta$ (\isn{rga.sgst\_gd}) is
derived along the shape of the antecedent: (\textsc{all}) binds $y$;
(\textsc{lt}) at the literal $\neg(y \ltn \bar\beta)$ marks $y$; the literal $\neg(S\,y = \bar\beta)$ is a term of \rga and is guarded by \cref{lem:app-gd}(5), its disjunction with $F(y)$ by (\textsc{op}); in $F(y)$ the application $\kc c \cdot y$
is guarded by (\textsc{self}) at the marked variable.  In the guard judgment the literal $\neg(y \ltn t)$ is the one that marks $y$: the literal $\neg(S\,y = t)$ has a successor on its left and marks no variable.  The literal $\neg(y \ltn t)$ is what the table adds to the transcribed clause.  The numeral
package is valued (\isn{rga.sri\_ordv\_num}), so \cref{thm:sound} applies to the host with the fixed-point rule (\isn{rga.sgf\_sound}; the obligation of that rule is \cref{prop:app-fix}) and, in the form \isn{rga.sri\_sound\_noX}, to the host with no extra rule, and gives soundness and consistency of both.

\subsubsection{The derivations at the numerals 0 and 1}

The following lemmas are stated in the mechanization for every host
with the empty bound list whose table has a constant with the code
$10$, the arity $1$ and this antecedent; they hold in both hosts of
the table.

\begin{lem}[\isn{sri\_host0.sgst\_A0}, \isn{sri\_host0.sgst\_E0},
\isn{sri\_host0.sgst\_I1}; \isn{rga.sgst\_lt01}]
\label{lem:app-sgst-01}
\vp{parts~1 and~3 derived, in a host with these data; part~2 classical, an admissible rule of such a host}
Let $\Delta$ be a well-formed context.
\begin{enumerate}
\item $\Delta \vdash A(0)$.
\item If $\Delta \vdash F(0)$, then $\Delta \vdash 0 = 1$.
\item $\Delta \vdash F(1)$.
\end{enumerate}
\end{lem}

\paragraph{Proof.}
1.  By universal introduction.  For $j$ with $\Theta \vdash j\NN$
the rule \isn{ir\_suc\_ne0} gives $\neg(S\,j = 0)$, the middle
disjunct of the instance of $A(0)$ at $j$.  2.  Rule (E) at the
slot $0$ from $F(0)$ and part~1.  3.  Let $D$ be $A(1), \Delta$.
\begin{center}
\small
\begin{tabular}{@{}rlll@{}}
\toprule
 & judgment & rule & from\\
\midrule
1 & $D \vdash A(1)$ & (hyp) & \\
2 & $D \vdash \neg(0 \ltn 1) \vee \bigl(\neg(S\,0 = 1) \vee
    F(0)\bigr)$ & instance at $0$ & 1\\
3 & $D \vdash 0 \ltn 1$ & \isn{rga.sgst\_lt01} & \\
4 & $D \vdash S\,0 = 1$ & reflexivity & \\
5 & $D \vdash F(0)$ & cases on 2 & 2, 3, 4\\
6 & $D \vdash 0 = 1$ & part~2 & 5\\
7 & $\Delta \vdash F(1)$ & (I) at the slot $1$ &
    6 and $\Delta \vdash 1\NN$\\
\bottomrule
\end{tabular}
\end{center}
Line~3 is a derivation in \rga, by computing the comparison term at
the numerals.  In line~5 the first two cases of line~2 contradict
lines~3 and~4 and give $F(0)$ by explosion.  Line~6 contains the
one step of rule (E), at the slot $0$.

\begin{prop}[\isn{rga.sgst\_F0\_bot}, \isn{rga.sgst\_F1},
\isn{rga.sgst\_not\_F0\_gfix}, \isn{rga.sgst\_not\_from\_F1\_gfix};
at the host with no extra rule \isn{rga.sgst\_F1\_noX},
\isn{rga.sgst\_not\_from\_F1\_noX}]
\label{prop:app-sgst}
At this table, for the host with the fixed-point rule:
\begin{enumerate}
\item \vp{derived, in the host} $F(0) \vdash 0 = 1$.
\item \vp{derived, in the host} $\emptyset \vdash F(1)$.
\item \vp{classical} $\emptyset \nvdash F(0)$.
\item \vp{classical} $F(1) \nvdash 0 = 1$.
\end{enumerate}
Parts~2 and~4 hold for the host with no extra rule as well.
\end{prop}

\paragraph{Proof.}
1.  \Cref{lem:app-sgst-01}(2) at the context $F(0)$, whose
premise is an instance of (hyp) (\isn{sri\_host0.sgst\_F0\_bot\_gen}).  2.
\Cref{lem:app-sgst-01}(3) at the empty context.  3.  If $F(0)$ were
derivable, \cref{lem:app-sgst-01}(2) would derive $0 = 1$, against
\cref{lem:app-sgst-tab} (\isn{sri\_sound.sgst\_not\_F0}).  4.  If $0 = 1$ were
derivable from $F(1)$, a cut against part~2 would derive $0 = 1$
from no hypothesis, against \cref{lem:app-sgst-tab}
(\isn{sri\_sound.sgst\_not\_from\_F1}).

\subsubsection{What is not shown}

Parts~3 and~4 of \cref{prop:app-sgst} are statements about every rule of the hosts they name (part~3 the host with the fixed-point rule, part~4 both hosts) at this table and this encoding of the clause.  They say nothing of
another encoding; \S\ref{sec:indrule} and \S\ref{sec:related} label
as argued what they say beyond them.  The numerals above $1$ are treated in
\S\ref{app:pf-ind-num}.

\subsection{The induction-rule control}
\label{app:pf-indrule}

This section proves \cref{prop:indrule} and the other statements of
\S\ref{sec:indrule} about the table of \S\ref{app:pf-lit}, the
parity table, with one rule added: part~2 of the proposition is
\cref{thm:app-oddeven}, part~3 is \cref{prop:app-extbot} with
\cref{prop:app-noE}, and part~4 is \cref{thm:app-nonadm}.  Throughout, $F(t)$
and $A(t)$ are as in \S\ref{app:pf-lit}, and ``the host'' is either
of the two hosts of that table unless one is named.

\subsubsection{The rule and the extended hosts}

For a formula $M$ with one distinguished variable let
\[
  A_M(t) \;\equiv\; \forall y.\ \neg(y \ltn t) \;\vee\;
  \bigl(\neg(S\,y = t) \vee M(y)\bigr)
\]
(\isn{rga.sgsi\_bodyS\_def}, \isn{rga.sgsi\_anteS\_def}): the
antecedent of the table with $M(y)$ in place of $F(y)$.  With $F$
as the motive, $A_M(t)$ is the antecedent $A(t)$ of the table
(\isn{rga.sgsi\_ante\_inst}).  The added rule is
\[
  \frac{\Gamma \ent \ri{\kc c}{t}{0=1} \qquad \Gamma \ent t\NN \qquad
        x\NN,\ \neg A_M(x) \ent M(x)}
       {\Gamma \ent M(t)}
\]
(the row \isn{sri\_tab.sgsi\_ind}, with the one introduction rule
\isn{sri\_tab.sgsi\_indI}).  Its side conditions are that $M$ is well-formed
in the extended language and has no free variable but the
distinguished one.  In the third premise, the \emph{closure
premise}, $x$ is a variable and the context consists of the two
hypotheses shown.  The row is stated for the constant $\kc c$ and
the consequent $0 = 1$, at this table.  It is monotone in the set of
judgments already derived and preserves well-formedness
(\isn{sri\_tab.sgsi\_mono}, \isn{sri\_tab.sgsi\_wff}), which are the two obligations
on an extra rule of a host.

\begin{defi}[\isn{rga.sgsi\_Xg\_def}, \isn{rga.sgsi\_Xn\_def}]
\label{def:app-ext}
The \emph{extended hosts} are the two hosts at the table of
\S\ref{app:pf-lit} whose extra rule is, respectively, the
fixed-point rule or the row, and the row alone.
\end{defi}

\begin{lem}[\isn{rga.sgsi\_host\_g}, \isn{rga.sgsi\_host\_n},
\isn{rga.sgsi\_rows\_g}, \isn{rga.sgsi\_rows\_n}]
\label{lem:app-ext}
\vp{classical}
Both extended hosts are hosts.  At every bound list, the step
relation of an extended host, the relation between a list of
derived judgments and a judgment that one rule adds, is the step
relation of the corresponding host or the row.
\end{lem}

\paragraph{Proof.}
The first statement is the two obligations above, together with
those of the fixed-point rule.  The second is the definition of the
step relation of a host, in which the extra rule is one disjunct.

\medskip
The extended hosts keep rules (I) and (E) for $\kc c$.  The
derivations below are at the empty bound list.

\subsubsection{The two motives and their closure premises}

The motives are ``$x$ is not $1$'', the formula $\neg(x = 1)$
(\isn{rga.sgsi\_S\_def}), and ``$x$ is not $0$'', the formula
$\neg(x = 0)$ (\isn{rga.sgsi\_S0\_def}).  Both meet the side
conditions of the row (\isn{rga.sgsi\_S\_wftx}, \isn{rga.sgsi\_S\_closed},
\isn{rga.sgsi\_S0\_wftx}, \isn{rga.sgsi\_S0\_closed}).  The closure premises
at the two motives are derived in every host at every table, without
the row.

\begin{lem}[\isn{sri\_host.sgsi\_A1\_at1},
\isn{sri\_host.sgsi\_closure}]
\label{lem:app-clo1}
Let $M$ be the motive $\neg(x = 1)$.
\begin{enumerate}
\item \vp{classical; an admissible rule of every host}
  If $\Delta$ is well-formed, $\Delta \vdash t\NN$ and
  $\Delta \vdash t = 1$, then $\Delta \vdash A_M(t)$.
\item \vp{derived, in every host}
  $x\NN,\ \neg A_M(x) \vdash \neg(x = 1)$.
\end{enumerate}
\end{lem}

\paragraph{Proof.}
1.  By universal introduction.  Let $\Theta \vdash j\NN$; the
instance to derive is
$\neg(j \ltn t) \vee \bigl(\neg(S\,j = t) \vee \neg(j = 1)\bigr)$.
The equation $j = 1$ is decided.  If $\neg(j = 1)$, the last
disjunct holds.  If $j = 1$, the middle disjunct holds: the equation $S\,j = t$ is decided; in the case $S\,j = t$, the equation $j = 1$ gives $S\,j = S\,1$ (\isn{ir\_suc\_eqI}), and with $S\,j = t$ and $t = 1$ this gives $S\,1 = 1$, which is $S\,1 = S\,0$; then $1 = 0$ by \isn{ir\_suc\_eqE}, which is
$S\,0 = 0$, against \isn{ir\_suc\_ne0}.  The guard literal
$\neg(j \ltn t)$ is not used.  2.  The equation $x = 1$ is decided
from $x\NN$.  If $\neg(x = 1)$, this is the claim.  If $x = 1$,
part~1 at the context $x = 1, x\NN, \neg A_M(x)$ gives $A_M(x)$,
against the hypothesis $\neg A_M(x)$, and explosion gives the claim.
The hypothesis $\neg A_M(x)$ is used once, in the case $x = 1$.

\begin{lem}[\isn{sri\_host.sgsi\_A0\_at0},
\isn{sri\_host.sgsi\_closure0}]
\label{lem:app-clo0}
Let $M$ be the motive $\neg(x = 0)$.
\begin{enumerate}
\item \vp{classical; an admissible rule of every host}
  If $\Delta$ is well-formed, $\Delta \vdash t\NN$ and
  $\Delta \vdash t = 0$, then $\Delta \vdash A_M(t)$.
\item \vp{derived, in every host}
  $x\NN,\ \neg A_M(x) \vdash \neg(x = 0)$.
\end{enumerate}
\end{lem}

\paragraph{Proof.}
1.  For $j$ with $\Theta \vdash j\NN$ the middle disjunct
$\neg(S\,j = t)$ of the instance holds: the equation $S\,j = t$ is
decided, and with $t = 0$ it gives $S\,j = 0$, against
\isn{ir\_suc\_ne0}.  Neither the guard literal nor the motive is
used.  2.  As part~2 of \cref{lem:app-clo1}, with $0$ for $1$.

\medskip
The row is also available at the level of derivability: in a host
whose extra rule contains the row, the three premises as derivable
judgments give the conclusion as a derivable judgment
(\isn{sri\_host.sgsi\_ir\_ind}).

\subsubsection{The derivation with a step of rule (E)}

\begin{prop}[\isn{rga.sgsi\_from\_F1}, \isn{rga.sgsi\_from\_F1\_noX};
generic form \isn{sri\_host0.sgsi\_from\_F1\_gen}]
\label{prop:app-fromF1}
\vp{derived, in the extended hosts}
$F(1) \vdash 0 = 1$, by the following lines, in which $G$ is the
context $F(1)$ and $M$ the motive $\neg(x = 1)$.
\begin{center}
\small
\begin{tabular}{@{}rlll@{}}
\toprule
 & judgment & rule & from\\
\midrule
1 & $G \vdash F(1)$ & (hyp) & \\
2 & $G \vdash 1\NN$ & rows of \rga & \\
3 & $x\NN,\ \neg A_M(x) \vdash \neg(x = 1)$ &
    \cref{lem:app-clo1}(2) & \\
4 & $G \vdash \neg(1 = 1)$ & the row at $t = 1$ & 1, 2, 3\\
5 & $G \vdash 1 = 1$ & reflexivity & 2\\
6 & $G \vdash 0 = 1$ & explosion & 4 and 5\\
\bottomrule
\end{tabular}
\end{center}
\end{prop}

\paragraph{Proof.}
Line~4 is the one application of the row; its conclusion $M(1)$ is
$\neg(1 = 1)$.  The lines use neither rule (I) nor rule (E).

\begin{prop}[\isn{rga.sgsi\_ext\_bot}, \isn{rga.sgsi\_ext\_bot\_noX};
generic form \isn{sri\_host0.sgsi\_ext\_bot\_gen}]
\label{prop:app-extbot}
\vp{derived, in the extended hosts}
$\emptyset \vdash 0 = 1$.
\end{prop}

\paragraph{Proof.}
$\emptyset \vdash F(1)$ by \cref{lem:app-sgst-01}(3), which holds in
the extended hosts because its hypotheses concern the constant, the
arity and the antecedent only; a cut against
\cref{prop:app-fromF1} gives the claim.  Unfolded, the derivation
is: the seven lines of \cref{lem:app-sgst-01}(3) at
$\Delta = \emptyset$, then the six lines of \cref{prop:app-fromF1},
then the cut.  It uses rule (I) once, at the slot $1$, rule (E)
once, at the slot $0$ in line~6 of \cref{lem:app-sgst-01}(3), and
the row once, at $t = 1$.

\subsubsection{The variant without a step of rule (E)}

\begin{lem}[\isn{sri\_host0.sgsi\_F0\_bot\_row},
\isn{sri\_host0.sgsi\_I1\_row}]
\label{lem:app-noE}
\vp{part~1 classical, an admissible rule of the extended hosts; part~2 derived, in the extended hosts}
Let $\Delta$ be a well-formed context (part~1 holds for any context).
\begin{enumerate}
\item If $\Delta \vdash F(0)$, then $\Delta \vdash 0 = 1$, by the
  row at $t = 0$ with the motive $\neg(x = 0)$.
\item $\Delta \vdash F(1)$, by a derivation without a step of rule
  (E).
\end{enumerate}
\end{lem}

\paragraph{Proof.}
1.  With $M$ the motive $\neg(x = 0)$:
\begin{center}
\small
\begin{tabular}{@{}rlll@{}}
\toprule
 & judgment & rule & from\\
\midrule
1 & $\Delta \vdash F(0)$ & the assumption & \\
2 & $\Delta \vdash 0\NN$ & \rga's row for zero & \\
3 & $x\NN,\ \neg A_M(x) \vdash \neg(x = 0)$ &
    \cref{lem:app-clo0}(2) & \\
4 & $\Delta \vdash \neg(0 = 0)$ & the row at $t = 0$ & 1, 2, 3\\
5 & $\Delta \vdash 0 = 0$ & reflexivity & 2\\
6 & $\Delta \vdash 0 = 1$ & explosion & 4 and 5\\
\bottomrule
\end{tabular}
\end{center}
2.  The seven lines of \cref{lem:app-sgst-01}(3), with line~6
justified by part~1 of the present lemma in place of
\cref{lem:app-sgst-01}(2).  Line~7 is the step of rule (I) at the
slot $1$.

\begin{prop}[\isn{rga.sgsi\_ext\_bot\_noE},
\isn{rga.sgsi\_ext\_bot\_noE\_noX}; generic form
\isn{sri\_host0.sgsi\_ext\_bot\_noE\_gen}]
\label{prop:app-noE}
\vp{derived, in the extended hosts}
$\emptyset \vdash 0 = 1$, by a derivation that applies rule (I)
once and the row twice and has no step of rule (E).
\end{prop}

\paragraph{Proof.}
A cut of \cref{lem:app-noE}(2) at the empty context against
\cref{prop:app-fromF1}.  The row is applied at $t = 0$, inside the
derivation of $F(1)$, and at $t = 1$.  The count concerns the rules
for the constant: the derivation also uses rules of \rga.

\medskip
A check that runs with the build (theory \isn{SGSI\_Check}) confirms
the claim about rule (E): the proofs of the two facts of
\cref{prop:app-noE} cite neither the rule (E) of derivability
(\isn{sri\_host.sri\_ir\_E}) nor its step form, nor any of the derivations
through rule (E) of \S\ref{app:pf-lit} and of this section; the constructor of rule (E)
is reached only through the monotonicity of the step relation, which
every host instance cites.  The extended hosts still have rule (E);
no host without rule (E) is built.

\subsubsection{The row is not admissible}

\begin{thm}[\isn{rga.sgsi\_not\_admissible\_gfix},
\isn{rga.sgsi\_not\_admissible\_noX}; generic form
\isn{sri\_host0.sgsi\_not\_admissible\_gen}]
\label{thm:app-nonadm}
Let $M$ be the motive $\neg(x = 1)$.  Each of the two hosts of the
table of \S\ref{app:pf-lit}, without the row, satisfies:
\begin{enumerate}
\item \vp{derived, in the host} $\emptyset \vdash F(1)$;
\item \vp{derived, in the host} $\emptyset \vdash 1\NN$;
\item \vp{derived, in the host}
  $x\NN,\ \neg A_M(x) \vdash M(x)$;
\item \vp{derived, in the host}
  $\emptyset \vdash \neg\neg(1 = 1)$;
\item \vp{classical} $\emptyset \nvdash \neg(1 = 1)$.
\end{enumerate}
So the host derives the three premises of the row at $t = 1$ and
this motive, and does not derive its conclusion $M(1)$.
\end{thm}

\paragraph{Proof.}
1.  \Cref{lem:app-sgst-01}(3).  2.  Rows of \rga.  3.
\Cref{lem:app-clo1}(2).  4.  Reflexivity at $1$ and the
introduction of a double negation (\isn{ir\_dnegI}).  5.  If
$\neg(1 = 1)$ were derivable, explosion with $1 = 1$ would derive
$0 = 1$ from no hypothesis, against \cref{lem:app-sgst-tab}.  The
generic form assumes that the host does not derive $0 = 1$; the two
named facts discharge the assumption by
\isn{rga.sgst\_consistent\_gfix} and \isn{rga.sgst\_consistent}.

\begin{cor}[\isn{rga.sgsi\_rows\_differ},
\isn{rga.sgsi\_rows\_differ\_noX}, \isn{rga.sgsi\_ent\_differ},
\isn{rga.sgsi\_ent\_differ\_noX}]
\label{cor:app-differ}
\vp{classical}
For each of the two hosts, the step relation of the extended host at
the empty bound list is not the step relation of the host, and the
extended host derives $0 = 1$ from no hypothesis while the host
does not; so the two derivability relations differ.
\end{cor}

\paragraph{Proof.}
By \cref{prop:app-extbot} and \cref{lem:app-sgst-tab}; equal step
relations would give equal derivability relations.

\subsubsection{The numerals}
\label{app:pf-ind-num}

The statements of this subsection are about the two hosts of
\S\ref{app:pf-lit}, without the row.  Their generic forms hold in
every host with the empty bound list and these data.

\begin{lem}[\isn{sri\_host0.sgsi\_I\_suc},
\isn{sri\_host0.sgsi\_A\_suc}, \isn{sri\_host0.sgsi\_excl};
\isn{rga.sgsi\_lt\_suc}]
\label{lem:app-num-step}
\vp{classical; admissible rules of a host with these data}
Let $\Delta$ be a well-formed context and $n$ a number.
\begin{enumerate}
\item If $\Delta' \vdash A(\bar n)$ for every well-formed
  $\Delta'$, then $\Delta \vdash F(\overline{n+1})$.
\item If $\Delta' \vdash F(\bar n)$ for every well-formed
  $\Delta'$, then $\Delta \vdash A(\overline{n+1})$.
\item If $\Delta \vdash A(t)$ and $\Delta \vdash F(t)$, for any
  context $\Delta$, then $\Delta \vdash 0 = 1$.
\end{enumerate}
\end{lem}

\paragraph{Proof.}
1.  Let $D$ be $A(\overline{n+1}), \Delta$.  The instance of the
hypothesis at $\bar n$ is
$\neg(\bar n \ltn \overline{n+1}) \vee
 \bigl(\neg(S\,\bar n = \overline{n+1}) \vee F(\bar n)\bigr)$.
\rga derives $\bar n \ltn \overline{n+1}$
(\isn{rga.sgsi\_lt\_suc}), and $S\,\bar n = \overline{n+1}$ holds by
reflexivity, so the cases give $D \vdash F(\bar n)$.  Rule (E) at
the slot $\bar n$ with $D \vdash A(\bar n)$ gives $D \vdash 0 = 1$,
and rule (I) at the numeral slot $\overline{n+1}$ discharges
$A(\overline{n+1})$.  This is the derivation of
\cref{lem:app-sgst-01}(3) at $n$ in place of $0$.  2.  By universal
introduction.  For $j$ with $\Theta \vdash j\NN$ the equation
$j = \bar n$ is decided.  If $j = \bar n$, the assumption
$\Theta \vdash F(\bar n)$ and the substitution of equals
(\isn{ir\_eq\_subs}, with the substitution law \isn{rga.sgsi\_F\_sub1}
of the rule-implication) give $F(j)$, the last disjunct of the
instance.  If $\neg(j = \bar n)$, then
$\neg(S\,j = S\,\bar n)$ by \isn{ir\_suc\_neI}, the middle disjunct.
The guard literal is not used.  3.  Rule (E) at the slot $t$.

\begin{prop}[\isn{sri\_host0.sgsi\_par\_gen}; at the host with the
fixed-point rule \isn{rga.sgsi\_odd\_F},
\isn{rga.sgsi\_even\_bot}]
\label{prop:app-par}
\vp{derived, in a host with these data, for each numeral}
Let $\Delta$ be a well-formed context.  If $n$ is even,
$\Delta \vdash A(\bar n)$ and $F(\bar n) \vdash 0 = 1$.  If $n$ is
odd, $\Delta \vdash F(\bar n)$.
\end{prop}

\paragraph{Proof.}
The two statements about $\Delta$ are proved together by induction
on $n$ in HOL, for all well-formed contexts: the host derives each
instance, and the induction is not a derivation in the host.  The
base case is \cref{lem:app-sgst-01}(1).  If $n$ is even, the
induction hypothesis gives $A(\bar n)$ at every well-formed context
and \cref{lem:app-num-step}(1) gives $F(\overline{n+1})$; if $n$ is
odd, the induction hypothesis gives $F(\bar n)$ and
\cref{lem:app-num-step}(2) gives $A(\overline{n+1})$.  For even $n$,
the context $F(\bar n)$ derives $F(\bar n)$ by (hyp) and
$A(\bar n)$ by the first statement, and
\cref{lem:app-num-step}(3) gives $0 = 1$
(\isn{sri\_host0.sgsi\_even\_bot\_gen}).

\begin{thm}[\isn{rga.sgsi\_F\_iff\_odd}, \isn{rga.sgsi\_bot\_iff\_even},
\isn{rga.sgsi\_F\_set\_odd}; at the host with no extra rule
\isn{rga.sgsi\_F\_iff\_odd\_noX},
\isn{rga.sgsi\_bot\_iff\_even\_noX},
\isn{rga.sgsi\_F\_set\_odd\_noX}; generic form
\isn{sri\_host0.sgsi\_iff\_gen}]
\label{thm:app-oddeven}
\vp{classical}
For each of the two hosts of the table of \S\ref{app:pf-lit} and
every $n$:
\begin{enumerate}
\item $\emptyset \vdash F(\bar n)$ exactly when $n$ is odd; so the
  set of the $n$ with $\emptyset \vdash F(\bar n)$ is the set of the
  odd numbers;
\item $F(\bar n) \vdash 0 = 1$ exactly when $n$ is even.
\end{enumerate}
\end{thm}

\paragraph{Proof.}
The directions from right to left are \cref{prop:app-par}.  If $n$
is even and $\emptyset \vdash F(\bar n)$, a cut against
$F(\bar n) \vdash 0 = 1$ derives $0 = 1$ from no hypothesis.  If $n$
is odd and $F(\bar n) \vdash 0 = 1$, a cut against
$\emptyset \vdash F(\bar n)$ does the same.  Both contradict
\cref{lem:app-sgst-tab}.  The generic form assumes that the host
does not derive $0 = 1$, and the six named facts discharge the
assumption by the consistency of the two hosts.  The passage from
the generic form to the two hosts is the only transfer in this
subsection.

\medskip
\vp{derived, in the hosts} The hosts also derive the disjunction at
a variable, $x\NN \vdash A(x) \vee F(x)$, by number induction
(\isn{rga.sgsi\_dich\_g}, \isn{rga.sgsi\_dich\_noX}), with the two
steps of \cref{lem:app-num-step} at a variable in place of a
numeral.

\paragraph{The clause as an equation on predicates.}
For a predicate $Q$ on the natural numbers let
\[
  \mathcal B(Q)(n) \;\;\Longleftrightarrow\;\;
  \text{not every $y < n$ with $y + 1 = n$ satisfies $Q(y)$}
\]
(\isn{sgsiB\_def}).  This definition and the next lemma are about
predicates in HOL and mention no host.  That $\mathcal B$ renders
the antecedent, with $Q(n)$ for $\emptyset \vdash F(\bar n)$, is an
identification by inspection; the mechanization has no statement
that links $\mathcal B$ with the hosts, and
\cref{thm:app-oddeven} is not proved from the lemma.

\begin{lem}[\isn{sgsiB\_0}, \isn{sgsiB\_Suc},
\isn{sgsi\_unfold\_unique}, \isn{sgsi\_B\_antitone},
\isn{sgsi\_prefix\_not1}]
\label{lem:app-sgsiB}
\vp{classical}
\begin{enumerate}
\item $\mathcal B(Q)(0)$ is false, and $\mathcal B(Q)(n+1)$ holds
  exactly when $Q(n)$ does not.
\item $Q = \mathcal B(Q)$ exactly when $Q$ is the predicate ``odd''.
\item If $Q$ implies $Q'$ at every number, then $\mathcal B(Q')$
  implies $\mathcal B(Q)$ at every number.
\item For the predicate $N$, ``$n$ is not $1$'':
  $\mathcal B(N)$ implies $N$ at every number, and ``odd'' does not
  imply $N$.
\end{enumerate}
\end{lem}

\paragraph{Proof.}
1.  No $y$ has $y + 1 = 0$; the only $y$ with $y + 1 = n + 1$ is
$n$, and $n < n + 1$.  2.  By part~1 the equation says that $Q(0)$
is false and $Q(n+1)$ is the negation of $Q(n)$; an induction on $n$
shows that exactly ``odd'' satisfies this.  3.  By part~1 at each
successor, and trivially at $0$.  4.  $\mathcal B(N)(1)$ is the
negation of $N(0)$ and is false, so $\mathcal B(N)$ fails at $1$;
and $1$ is odd.

\medskip
Part~4 is the pattern of \cref{thm:app-nonadm} on the side of predicates: the predicate ``$n$ is not $1$'' is closed under the clause and does not contain the odd number $1$, while the only solution of the equation (part~2) contains $1$.

\subsubsection{A table whose antecedent mentions its constant under
a negation}

Let the data be those of \S\ref{app:pf-lit} with the antecedent
\[
  \forall y.\ \neg(y \ltn t) \;\vee\;
  \bigl(\neg(S\,y = t) \vee \neg F(y)\bigr)
\]
(\isn{rga.sgsi\_nante}).

\begin{lem}[\isn{rga.sgsi\_ngd}, \isn{rga.sgsi\_ntab},
\isn{rga.sgsi\_nsound}, \isn{rga.sgsi\_nconsistent},
\isn{rga.sgsi\_nsound\_gfix}, \isn{rga.sgsi\_nconsistent\_gfix}]
\label{lem:app-ntab}
\vp{classical}
These data form a table over the numeral package.  The hosts at it,
with and without the fixed-point rule, are sound and do not derive
$0 = 1$ from no hypothesis.
\end{lem}

\paragraph{Proof.}
As \cref{lem:app-sgst-tab}.  The one new step is in the guard
judgment: $\neg F(y)$ is guarded by (\textsc{op}) for the negation
over the judgment for $F(y)$, which holds by (\textsc{self}) at the
marked variable $y$ (\isn{sri\_cod.sgsi\_gd\_neg}).  The guard
judgment does not distinguish a positive from a negated mention of
the constant.  Soundness and consistency are \cref{thm:sound} at
this table.

\medskip
These are instances of soundness at every table over a valued order
package and say nothing particular to the negation.  Nothing is
shown about the row at this table: whether a rule of this shape is
admissible there is not settled.

\subsubsection{What is not shown}
\label{app:pf-ind-not}

The mechanization and this section leave the following open or
unbuilt.
\begin{itemize}
\item No rule of the shape of the row is shown sound or admissible
  at any table, the table of the preceding subsection included.
\item The row is an elimination rule.  That it is interderivable with a left rule of the same content, by hypothesis and cut and once both carry the number premise, is argued and is not built; that its closure hypothesis $\neg A_M(x)$ renders the body of the source's clause is an identification by inspection, as \S\ref{sec:indrule} says, and is not built either.
\item The link between $\mathcal B$ and the antecedent is by
  inspection.
\item Nothing is shown about the logic of~\cite{guermond25ground},
  and its derivation is not replayed: each application of the row
  above has one motive, and the auxiliary predicate of that
  derivation does not occur.
\item Two statements of \S\ref{sec:indrule} are argued and not
  mechanized.  The first is that a rule of the same shape, with the
  motive $\neg(x = 1)$, gives $0 = 1$ at the table whose antecedent
  at $t$ is $\forall y.\ \neg(y \ltn t) \vee F(y)$, where the
  closure premise uses the guard literal in place of the successor
  literal; no table of that shape is built.  The second is that the
  table of \S\ref{app:pf-lit} is not special among the tables whose
  antecedent mentions the constant positively.
\item \Cref{thm:app-nonadm}(5), \cref{cor:app-differ} and
  \cref{thm:app-oddeven} are classical: they rest on the consistency
  of the two hosts at this table, which is \cref{thm:sound} there.
\end{itemize}

\subsection{The control for the slot restriction of the grammar}
\label{app:pf-slotgram}

This section proves \cref{prop:slotgram}.  The control keeps every
hypothesis of \cref{thm:sound} and removes one condition of the added
grammar clause of \S\ref{sec:gfix}: that each slot of a
rule-implication in the body is a slot term.

\subsubsection{The relaxed grammar, the relaxed rule and the two hosts}

The \emph{relaxed grammar} (\isn{sri\_tab.sgfR\_pos},
\isn{sri\_tab.sgfR\_neg}) has the ten clauses of the full grammar
(\S\ref{app:dec-defs}), with one change: its clause for a
rule-implication, \isn{sri\_tab.sgfR\_pos\_ri}, asks that the
constant is a constant of the table, that the number of slots is its
arity and that the consequent is positive, and has no premise on the
slots.  The clause for the recursion variable applied to a slot term
is unchanged.  \vp{classical} Every body of the full grammar is a
body of the relaxed grammar (\isn{sri\_tab.sgfR\_of\_sgf}).  The
\emph{relaxed rule} (\isn{sri\_tab.sgfR\_gfix}) is the fixed-point
rule of the host (\isn{sri\_tab.sgf\_gfix}) with the relaxed grammar
in the place of the full grammar in its side condition, and nothing
else changed; every step of the fixed-point rule is a step of the
relaxed rule (\isn{sri\_tab.sgfR\_of\_gfix}).  The check theory of
the session compares the clauses and the rule with those of the host,
statement by statement.

The table is that of \S\ref{app:pf-strict}: the numeral package, one
constant $\kc c$ (the code $10$) of arity one and rank $0$, and
$\ante(\kc c, t) = t$ (\isn{rga.scs\_tab}, \cref{lem:app-scs-tab}).
Two hosts at this table have the relaxed rule: the host whose extra
rule is the relaxed rule, and the host whose extra rule admits a step
of either rule (\isn{rga.sgfr\_host}, \isn{rga.sgfr\_host\_both}).
Both are hosts in the sense of Definition~\ref{def:host} with another
extra rule, at the empty bound list; no soundness theorem is stated
for them, and by part~3 of the proposition they derive $0 = 1$.

\subsubsection{The body}

The body is $\Phi \equiv \lambda w.\,\lambda x.\ (x = 0) \wedge
\ri{\kc c}{w \cdot 1}{0=1}$ (\isn{rga.sgfr\_Phi\_def}, with the
point variable as the de~Bruijn index $0$ and the recursion variable
as the index $1$), and the motive is $c(x) \equiv (x = 1)$
(\isn{rga.sgfr\_c\_def}).  Write $W \equiv \fix\,\Phi$.

\medskip
\noindent\textbf{\Cref{prop:slotgram}, part~1}
(\isn{rga.sgfr\_pos\_relaxed}, \isn{rga.sgfr\_not\_pos\_landed}).
\vp{classical}
\emph{$\Phi$ is positive in the relaxed grammar at this table, and it
is not positive in the full grammar.}

\paragraph{Proof.}
A conjunction is the negation of a disjunction of negations.  In the
relaxed grammar the conjunct $x = 0$ does not contain the recursion
variable, and the conjunct $\ri{\kc c}{w \cdot 1}{0=1}$ is positive
by the relaxed clause, since $\kc c$ is a constant of arity one and
the consequent $0 = 1$ does not contain the recursion variable.  In
the full grammar the same analysis reaches the rule-implication,
which contains the recursion variable.  It is no application of the
recursion variable to a slot term, no disjunction, negation or
universal, and the clause for a rule-implication does not apply: its
slot $w \cdot 1$ is an application, and a slot term is a variable
below the recursion variable, zero or a successor of a slot term.

\medskip
\noindent\textbf{\Cref{prop:slotgram}, part~2}
(\isn{rga.sgfr\_landed\_sound}, \isn{rga.sgfr\_landed\_consistent}).
\vp{classical}
\emph{The host at this table, with the fixed-point rule at the full
grammar, is sound for its evaluation and does not derive $0 = 1$ from
no hypothesis.}

\paragraph{Proof.}
The data form a table (\cref{lem:app-scs-tab}) and the numeral
package is valued, so \cref{thm:sound} applies
(\isn{rga.sgfr\_landed\_sound}); consistency follows.  This host and
the host of part~3 with the relaxed rule alone differ only in the
extra rule.

\subsubsection{The derivation}

The term $W \cdot t$ reduces by three head steps to the body at $t$
with $W$ for the recursion variable,
$(t = 0) \wedge \ri{\kc c}{W \cdot 1}{0=1}$, so a derivation of that formula gives
one of $W \cdot t$ and a refutation of it gives a refutation of
$W \cdot t$, by conversion.

\medskip
\noindent\textbf{\Cref{prop:slotgram}, part~3}
(\isn{sri\_host0.sgfr\_contra\_gen}; \isn{rga.sgfr\_contra},
\isn{rga.sgfr\_contra\_both}).
\vp{derived, in every host at a table with this constant, arity and
antecedent whose extra rule contains the relaxed rule}
\emph{The host derives the following seven judgments, the last of
which is $\emptyset \vdash 0 = 1$.}
\begin{center}
\small
\begin{tabular}{@{}rll@{}}
\toprule
 & judgment & by\\
\midrule
1 & $\emptyset \vdash \neg(W \cdot 1)$ & $\neg(1 = 0)$; the body at $1$ refuted; conversion\\
2 & $\emptyset \vdash (W \cdot 1)\NN$ & 1: a refuted formula is a number\\
3 & $W \cdot 1 \vdash 0 = 1$ & explosion, 1 against the hypothesis\\
4 & $\emptyset \vdash \ri{\kc c}{W \cdot 1}{0=1}$ & rule (I) at the slot $W \cdot 1$, from 2 and 3\\
5 & $\emptyset \vdash W \cdot 0$ & $0 = 0$ and 4; conversion\\
6 & $i\NN,\ (i = 0) \wedge \ri{\kc c}{(\lambda x.\,c(x)) \cdot 1}{0=1}
     \vdash c(i)$ & rule (E); ex falso\\
7 & $\emptyset \vdash c(0)$, which is $0 = 1$ & the relaxed rule at the point $0$, from 5, 6 and $0\NN$\\
\bottomrule
\end{tabular}
\end{center}

\paragraph{Proof.}
Line~1.  \rga refutes $1 = 0$ (\isn{ir\_suc\_ne0}), so the conjunction
$(1 = 0) \wedge \ri{\kc c}{W \cdot 1}{0=1}$ is refuted, and the three
head steps, taken backward under the negation, give
$\neg(W \cdot 1)$.  Line~2 (\isn{sri\_host0.sgfr\_N\_of\_neg}).  The
truth values of \rga are the numbers $0$ and $1$, and \rga has the
rule that from $\neg a$ infers $a = 0$; an equation between two terms
gives that each is a number.  This is a rule of every host, since a
step of \rga is a step of the host (Definition~\ref{def:host}).
Line~3.  The antecedent of $\kc c$ at the slot $W \cdot 1$ is
$W \cdot 1$; with it as hypothesis, line~1 weakened and explosion
(\isn{ir\_negE}) give $0 = 1$.  Line~4 is an instance of rule (I) of
the host, with its slot premise: the premise is line~2, and the
hypothetical derivation is line~3.  Line~5.  With $0 = 0$ and line~4
the body at $0$ is derived, and the three head steps give
$W \cdot 0$.  Line~6 is the closure premise of the rule at the motive
$c$: its context is $i\NN$ and the body at $i$ with $\lambda x.\,c(x)$
for the recursion variable.  From the second conjunct, the
rule-implication $\ri{\kc c}{(\lambda x.\,c(x)) \cdot 1}{0=1}$,
rule (E) gives $0 = 1$ once its antecedent is derived; the antecedent
at this slot is the slot, $(\lambda x.\,c(x)) \cdot 1$, which reduces
by one head step to $1 = 1$ and is therefore derivable by conversion.
From $0 = 1$ every well-formed formula follows, in particular $c(i)$,
the equation $i = 1$.  Line~7.  The relaxed rule applies at $\Phi$,
which is positive in the relaxed grammar by part~1, with the premise
$W \cdot 0$ of line~5, the closure premise of line~6 and $0\NN$; the
variable $i$ is fresh.  Its conclusion is $c(0)$, the equation
$0 = 1$.

Line~7 is the only line that is not a derivation of the host of
part~2: lines~1 to~5 use \rga's rules, conversion and rule (I) with
its slot premise, and line~6 uses rule (E).  The two instances of the
rule-implication differ in their slot, and with it in their
antecedent: at the fixed point the antecedent $W \cdot 1$ is refuted
(line~1), which is what makes line~4 derivable through line~2, and at
the motive the antecedent is derivable, which is what line~6 uses.
The closure premise relates the motive to the body only where the
body holds, and the fixed point is false at $1$.

The statements \isn{rga.sgfr\_contra} and
\isn{rga.sgfr\_contra\_both} are the instances at the two hosts of
this section; they are stated with the host's step relation written
out at the constants, arities, antecedents, extra rule and empty
bound list of the table.  \vp{classical} With part~2, the step
relations of the host with the relaxed rule and of the host with the
fixed-point rule differ.

\subsubsection{What is not shown}

\begin{itemize}
\item The control is one body at one table.  The mechanization
  states the derivation for the grammar with the slot condition
  removed entirely, and for every extra rule that contains the
  relaxed rule.  That the seven lines go through under a narrower
  relaxation of the condition that still admits $\Phi$ (for
  instance, slots in which the recursion variable is applied to a
  slot term) is argued, from the fact that line~7 is the only use of
  the rule; no such grammar is built.
\item Nothing is shown about a slot that is the recursion variable
  itself.  \S\ref{sec:gfix} argues that the mechanism of the
  derivation is absent there; no grammar with such slots is shown
  sound.
\item Nothing is shown about the other premises of the clause, about
  a rule-implication in negative position, or about other tables.
\item Part~2 is classical: it rests on \cref{thm:sound} at this
  table.
\end{itemize}

\providecommand{\kitB}[2]{\mathrm{B}(#1, #2)}               %
\providecommand{\kitW}{W}                                   %

\providecommand{\kitpred}{\mathit{pred}}                    %

\subsection{Induction along a table constant: the derived rules and the worked example}
\label{app:kit-top}

This section proves \cref{prop:kit} and gives the two derivations of
\S\ref{sec:worked} line by line, in the format of
\S\ref{app:pf-strict}: the rows that the derivations use, then
numbered lines.  The setting is the locale \isn{sgf\_ex} of the
mechanization: a host with the fixed-point rule, at the empty bound
list, at a table $T = (E, \ar, \lv, \ante)$ over an order package,
with a constant $\kc k \in E$ of arity $2$.  The order package is
arbitrary; no result of this section before the last paragraph of
\S\ref{app:kit-ex} uses a valued package or soundness.  Throughout,
$\vdash$ is the entailment of this host, ``well-formed'' without
qualification means well-formed in the extended language, and a
context is well-formed when each of its members is.  The conventions on Isabelle names are those of the head of this
appendix.  The names with
the prefix \isn{sgf\_ex.} belong to the locale \isn{sgf\_ex}; among
them \isn{sgf\_ex.sgf\_accBd}, \isn{sgf\_ex.sgf\_accPhi} and
\isn{sgf\_ex.sgf\_accC} are constants and \isn{sgf\_ex.sgf\_accW} is
an abbreviation, and the others are facts.  The instances at the
predecessor table and the relation term \isn{rga.sgr\_predR} with
its two head steps are of the context \isn{rga}.

\subsubsection{The predicate, and the rows used}
\label{app:kit-def}

For a term $x$ and a term $Q$ let
\[
  \kitB{x}{Q} \;\equiv\; \forall y.\ \ri{\kc k}{x, y}{Q \cdot y}
\]
(\isn{sgf\_ex.sgf\_accBd}); the consequent of the rule-implication is $Q$
\emph{applied} to the bound variable.  The body of the fixed point
is $\Phi \equiv \kitB{x}{w}$ with the point variable $x$ and the
recursion variable $w$ (\isn{sgf\_ex.sgf\_accPhi}), and
$\kitW \equiv \Wri{\kc k}$ is the fixed-point term of $\Phi$
(\isn{sgf\_ex.sgf\_accW}); $\kitW$ is closed.  The main text writes
$\Wri{\kc k}(x)$ for $\kitW \cdot x$ and writes the consequent of
the body as $c(y)$ where the mechanization has the $\beta$-redex
$(\lambda v.\,c) \cdot y$; the two forms convert into each other by
one head step, and the lines below show the step where a derivation
performs one.

The derivations of this section use the following rows and derived
rules of the host.  The rows of \rga are available at contexts and
conclusions of the extended language through the restated rows of
the host (\S\ref{app:s4-empty}); their names in the mechanization
carry the prefix \isn{kS.}, the entailment of the host's step
relation.
\begin{center}
\small
\begin{tabular}{@{}lll@{}}
\toprule
name & rule & side conditions\\
\midrule
(hyp) & $c, \Gamma \vdash c$ & $c$ well-formed\\
(wk) & from $\Gamma \vdash c$ infer $\Gamma' \vdash c$ &
   $\Gamma \subseteq \Gamma'$\\
(conv) & from $\Gamma \vdash c'$ infer $\Gamma \vdash c$ &
   $c$ reduces to $c'$ by one head step\\
(conv$^{-}$) & from $\Gamma \vdash c$ infer $\Gamma \vdash c'$ &
   $c$ reduces to $c'$ by one head step\\
($\forall$I) & from $v_i\NN, \Gamma \vdash b(v_i)$ infer
   $\Gamma \vdash \forall y.\,b(y)$ &
   $i$ fresh for $\Gamma$ and $b$; $\Gamma$ well-formed\\
($\forall$E) & from $\Gamma \vdash \forall y.\,b(y)$ and
   $\Gamma \vdash m\NN$ infer $\Gamma \vdash b(m)$ & \\
($\vee$I) & from $\Gamma \vdash a$ infer $\Gamma \vdash a \vee b$,
   and likewise on the right & the other disjunct well-formed\\
($\vee$E) & from $\Gamma \vdash a \vee b$, $a, \Gamma \vdash c$ and
   $b, \Gamma \vdash c$ infer $\Gamma \vdash c$ & \\
($\neg$E) & from $\Gamma \vdash \neg a$ and $\Gamma \vdash a$ infer
   $\Gamma \vdash c$ & $c$ well-formed\\
(I) & from $\Gamma \vdash t_1\NN$, $\Gamma \vdash t_2\NN$ and
   $\ante(\kc k, t_1, t_2), \Gamma \vdash b$ infer
   $\Gamma \vdash \ri{\kc k}{t_1, t_2}{b}$ &
   $\kc k \in E$, arity, language guard\\
(E) & from $\Gamma \vdash \ri{\kc k}{t_1, t_2}{b}$ and
   $\Gamma \vdash \ante(\kc k, t_1, t_2)$ infer $\Gamma \vdash b$ &
   $\kc k \in E$, arity, language guard\\
(Fix$_{\kitW}$) & from $\Gamma \vdash \kitW \cdot x$,
   $\Gamma \vdash x\NN$ and
   $v_i\NN,\ \kitB{v_i}{\lambda v.\,c},\ \Gamma \vdash c(v_i)$ infer
   $\Gamma \vdash c(x)$ &
   $c$ well-formed; $i$ fresh for $\Gamma$ and $c$\\
\bottomrule
\end{tabular}
\end{center}
The rows (I) and (E) are the host's rules at the constant $\kc k$
(\isn{sri\_host0.sri\_ir\_I}, \isn{sri\_host.sri\_ir\_E}).  The mechanization
has ($\forall$E) in two forms, one that concludes $b(m)$
(\isn{kS.ir\_univE}) and one that concludes the redex
$(\lambda y.\,b(y)) \cdot m$ (\isn{kS.ir\_allE}), and ($\forall$I)
in the form above (\isn{kS.ir\_allI\_fr}) and in a form for the
context that consists of the one hypothesis $v_0\NN$
(\isn{kS.ir\_allI\_open}).  The further rules about numbers and
equations are named at the lines that use them.

\begin{lem}[The body is positive; fold and unfold; the rule at
$\kitW$; \isn{sgf\_ex.sgf\_acc\_pos},
\isn{sgf\_ex.sgf\_acc\_W\_steps}, \isn{sgf\_ex.sgf\_acc\_W\_fold},
\isn{sgf\_ex.sgf\_acc\_W\_unfold}, \isn{sgf\_ex.sgf\_acc\_unfold},
\isn{sgf\_ex.sgf\_acc\_ir\_gfix}]
\label{lem:kit-fold}
\vp{classical}
\begin{enumerate}
\item The body $\Phi$ is positive in the recursion variable, in the full grammar.
\item For every well-formed $x$, the term $\kitW \cdot x$ reduces to
  $\kitB{x}{\kitW}$ by three head steps.  Hence, as admissible rules
  of the host, $\Gamma \vdash \kitB{x}{\kitW}$ gives
  $\Gamma \vdash \kitW \cdot x$ (\emph{fold}), and conversely
  (\emph{unfold}).
\item The row (Fix$_{\kitW}$) of the table above is an instance of
  the fixed-point rule of the host.
\end{enumerate}
\end{lem}

\paragraph{Proof.}
(1)~By the clauses of the grammar: a universal quantifier over a
positive body (\isn{sri\_tab.sgf\_pos\_all}); a rule-implication
with slot terms and a positive consequent, the added clause
(\isn{sri\_tab.sgf\_pos\_ri}); the recursion variable applied to a
slot term (\isn{sri\_tab.sgf\_pos\_app}).  The slots are the point
variable and the variable bound by the quantifier, and a variable
below the recursion variable's index is a slot term
(\isn{rga.sgf\_slot\_var}).
(2)~The fixed-point term is the fixed-point former of \rga applied
to $\lambda w\,x.\,\Phi$.  The first head step unfolds the former,
the second substitutes $\kitW$ for $w$, and the third substitutes
$x$ for the point variable.  Fold is three applications of (conv)
and unfold three applications of (conv$^{-}$).
(3)~The fixed-point rule~\eqref{eq:gfix} at the body $\Phi$
(\isn{sgf\_host.sgf\_ir\_gfix}) has the step premise
$v_i\NN,\ \Phi[\lambda v.\,c / w][v_i / x],\ \Gamma \vdash c(v_i)$.
The substitution instance of the body is the term
$\kitB{v_i}{\lambda v.\,c}$ (\isn{sgf\_ex.sgf\_acc\_unfold}; the two terms
are equal, with no conversion).  The side conditions of the rule on
the body hold by part~1 and because $\Phi$ is well-formed and
$\lambda w\,x.\,\Phi$ is closed.

\begin{lem}[Introduction of $\kitW$;
\isn{sgf\_ex.sgf\_acc\_W\_intro}]
\label{lem:kit-intro}
\vp{classical; an admissible rule of the host}
Let $\Gamma$ be well-formed and $\Gamma \vdash a\NN$.  If for every
$i$ that is not free in $\Gamma$
\[
  \ante(\kc k, a, v_i),\ v_i\NN,\ \Gamma \vdash \kitW \cdot v_i ,
\]
then $\Gamma \vdash \kitW \cdot a$.
\end{lem}

\paragraph{Proof.}
Take $i$ fresh for $\Gamma$ and for $a$.
\begin{center}
\small
\begin{tabular}{@{}rlll@{}}
\toprule
 & judgment & rule & from\\
\midrule
1 & $\ante(\kc k, a, v_i),\ v_i\NN,\ \Gamma \vdash \kitW \cdot v_i$
  & the premise at $i$ & \\
2 & $v_i\NN, \Gamma \vdash a\NN$ & (wk) & $\Gamma \vdash a\NN$\\
3 & $v_i\NN, \Gamma \vdash v_i\NN$ & (hyp) & \\
4 & $v_i\NN, \Gamma \vdash \ri{\kc k}{a, v_i}{\kitW \cdot v_i}$
  & (I) at the slots $a, v_i$ & 2, 3, 1\\
5 & $\Gamma \vdash \forall y.\ \ri{\kc k}{a, y}{\kitW \cdot y}$
  & ($\forall$I) at $i$ & 4\\
6 & $\Gamma \vdash \kitW \cdot a$ & fold, \cref{lem:kit-fold}(2) & 5\\
\bottomrule
\end{tabular}
\end{center}
Line~5 is $\Gamma \vdash \kitB{a}{\kitW}$.  The term $a$ is
well-formed because $a\NN$ is derivable, which fold uses.  Rule (I)
discharges the antecedent in line~4, and its slot premises are
lines~2 and~3.

\subsubsection{Rules~1 and~2 of \cref{prop:kit}}
\label{app:kit-r12}

\medskip
\noindent\textbf{\Cref{prop:kit}, rule~2}
(\isn{sgf\_ex.sgr\_BdE0}).
\vp{classical; an admissible rule of the host}
\emph{For every context $\Delta$: if
$\Delta \vdash \kitB{x}{\lambda v.\,c}$, $\Delta \vdash m\NN$ and
$\Delta \vdash \ante(\kc k, x, m)$, then $\Delta \vdash c(m)$.}

\paragraph{Proof.}
\begin{center}
\small
\begin{tabular}{@{}rlll@{}}
\toprule
 & judgment & rule & from\\
\midrule
1 & $\Delta \vdash \forall y.\ \ri{\kc k}{x, y}{(\lambda v.\,c) \cdot y}$
  & first premise & \\
2 & $\Delta \vdash \ri{\kc k}{x, m}{(\lambda v.\,c) \cdot m}$
  & ($\forall$E) at $m$ & 1, $\Delta \vdash m\NN$\\
3 & $\Delta \vdash (\lambda v.\,c) \cdot m$
  & (E) at the slots $x, m$ & 2, third premise\\
4 & $\Delta \vdash c(m)$ & (conv$^{-}$), $\beta$ & 3\\
\bottomrule
\end{tabular}
\end{center}
The term $m$ is well-formed because $m\NN$ is derivable, which the
head step of line~4 uses.  The rule holds at every context; the
context is not assumed well-formed.  The statement of the main text
writes the first premise with the consequent $c(y)$; the mechanized
premise has the redex of line~1, and line~4 removes the redex.

\medskip
\noindent\textbf{\Cref{prop:kit}, rule~1}
(\isn{sgf\_ex.sgr\_acc\_ind}).
\vp{classical; an admissible rule of the host}
\emph{Let $\Gamma$ be a well-formed context and $c$ a well-formed
term.  Let $\Gamma \vdash \kitW \cdot x$ and $\Gamma \vdash x\NN$.
Suppose that for every well-formed context $\Delta$ that derives
every term that $\Gamma$ derives, and for every term $z$ that is
well-formed in \rga's language: if $\Delta \vdash z\NN$ and
$\Delta \vdash \kitB{z}{\lambda v.\,c}$, then
$\Delta \vdash c(z)$.  Then $\Gamma \vdash c(x)$.}

\paragraph{Proof.}
Take $i$ fresh for $\Gamma$ and for $c$, and let $\Delta_0$ be the
context $v_i\NN,\ \kitB{v_i}{\lambda v.\,c},\ \Gamma$.  The context
$\Delta_0$ is well-formed, and $\Delta_0$ derives every term that
$\Gamma$ derives, by (wk).  The variable $v_i$ is a well-formed term
of \rga's language.
\begin{center}
\small
\begin{tabular}{@{}rlll@{}}
\toprule
 & judgment & rule & from\\
\midrule
1 & $\Delta_0 \vdash v_i\NN$ & (hyp) & \\
2 & $\Delta_0 \vdash \kitB{v_i}{\lambda v.\,c}$ & (hyp), (wk) & \\
3 & $\Delta_0 \vdash c(v_i)$
  & the supposition at $\Delta_0$ and $z = v_i$ & 1, 2\\
4 & $\Gamma \vdash c(x)$ & (Fix$_{\kitW}$) &
  $\Gamma \vdash \kitW \cdot x$, $\Gamma \vdash x\NN$, 3\\
\bottomrule
\end{tabular}
\end{center}
So rule~1 is the row (Fix$_{\kitW}$) with its step premise restated:
the step is asked at every extension of the context and at every
term $z$, where the row asks the step at one context and at a fresh
variable.  The restated form is the form that an induction inside
another derivation consumes, since the step is then available under
further hypotheses.  The supposition is a statement of HOL about
derivability, which is why rule~1 is an admissible rule and not a
row.

\subsubsection{Induction along \iga's accessibility atom, in the host}
\label{app:kit-ti}

Rules~3 and~4 relate $\kitW$ to the atom $\Acc_D$ of \iga.  The host
derives everything that \iga derives (\cref{thm:empty}, \S\ref{app:s4-empty}), and the
proofs below use two derived rules about the atom whose statements
go beyond that inclusion: their contexts and, for the second, their
motive are of the extended language.  Both are facts of the locale
\isn{sgf\_hostG} of \S\ref{app:s4-empty}, of which the host with the
fixed-point rule is an instance.  Recall the restricted entailment
of that section: $\Gamma \appentR c$ holds when $\Gamma \vdash c$ and
$c$ is well-formed in \rga's language.

\begin{lem}[Accessibility in the host;
\isn{sgf\_hostG.sgv\_acc\_intro}, \isn{sgf\_hostG.sgv\_TI},
\isn{sgf\_hostG.sgv\_g\_IH}]
\label{lem:kit-acc}
\vp{classical; admissible rules of the host}
Let $R$ be a closed term that is well-formed in \rga's language, and
let $\Gamma$ be a well-formed context.
\begin{enumerate}
\item \emph{Introduction.}  Let $x$ be well-formed in \rga's
  language.  Suppose that for every well-formed context $\Delta$
  that derives every term that $\Gamma$ derives, and every $j$ with
  $\Delta \appentR j\NN$:
  $\Delta \appentR \neg(R \cdot j \cdot x) \vee \Acc_R \cdot j$.
  Then $\Gamma \appentR \Acc_R \cdot x$.
\item \emph{Induction.}  Let $c$ be well-formed in the extended
  language, $\Gamma \vdash \Acc_R \cdot x$ and
  $\Gamma \vdash x\NN$.  Suppose that for every well-formed context
  $\Delta$ that derives every term that $\Gamma$ derives, and every
  $z$ well-formed in \rga's language: if $\Delta \vdash z\NN$ and
  $\Delta \vdash \forall y.\ \neg(R \cdot y \cdot z) \vee c(y)$,
  then $\Delta \vdash c(z)$.  Then $\Gamma \vdash c(x)$.
\item \emph{Use of the induction hypothesis.}  For every context
  $\Gamma$: if
  $\Gamma \vdash \forall y.\ \neg(R \cdot y \cdot z) \vee c(y)$,
  $\Gamma \vdash R \cdot y \cdot z$ and $\Gamma \vdash y\NN$, then
  $\Gamma \vdash c(y)$.
\end{enumerate}
\end{lem}

\paragraph{Proof.}
(1)~The relation $\appentR$ satisfies the closure properties of
\iga's entailment (\S\ref{app:s4-empty},
\isn{sgf\_hostG.sgv\_gcalc\_gfix}), so every derived rule that the
\iga development proves from those closure properties holds for
$\appentR$.  One such imported rule (\isn{rga.acc\_unfoldI}, not
transcribed) says that $\Acc_R \cdot x$ follows from the unfolded
body $\forall y.\ \neg(R \cdot y \cdot x) \vee \Acc_R \cdot y$.  The
unfolded body is derived by a universal introduction in extension
form (\isn{sgf\_hostG.sgv\_wpI\_allR}): to derive
$\Gamma \appentR \forall y.\,b(y)$ at a well-formed $\Gamma$, derive
$\Delta \appentR b(j)$ at every well-formed extension $\Delta$ and
every $j$ with $\Delta \appentR j\NN$.  The extension form follows
from ($\forall$I) at a fresh variable.

(2)~The atom $\Acc_R$ is a fixed point of \iga, with a body
$\Phi_R$ that is positive in \iga's grammar (imported, not
transcribed: \isn{rga.acc\_as\_gfix}, \isn{rga.pos\_accPhi},
\isn{rga.closed\_accPhi}).  The
fixed-point rule of the locale applies to this body at a motive of
the extended language (\isn{sgf\_hostG.sgv\_ir\_gi}): take $i$ fresh
for $\Gamma$ and $c$; the step premise of the rule has, as its
second hypothesis, the body $\Phi_R$ at the point $v_i$ with
$\lambda v.\,c$ in place of the recursion variable, which is the
term $\forall y.\ \neg(R \cdot y \cdot v_i) \vee
(\lambda v.\,c) \cdot y$.  The supposition is stated with $c(y)$ in
place of the redex.  The passage between the two forms of the
hypothesis, by ($\forall$E), ($\vee$E), a head step, ($\forall$I)
and a cut, is bookkeeping.  With the hypothesis in the form of the
supposition, the supposition at the context
$v_i\NN,\ \forall y.\ \neg(R \cdot y \cdot v_i) \vee c(y),\ \Gamma$
and at $z = v_i$ gives the step premise, exactly as in the proof of
rule~1.  The host has this rule at a motive of the extended language
because its fixed-point rule reads motives over the extended
language (\S\ref{sec:gfix}); \iga's own rule is stated for motives
of \rga's language.

(3)~($\forall$E) at $y$ gives
$\Gamma \vdash \neg(R \cdot y \cdot z) \vee c(y)$
(\isn{sgf\_hostG.sgv\_univE\_disj}; the substitution leaves the
closed term $R$ and the term $z$ unchanged), and the second premise
excludes the left disjunct (\isn{kS.sgv\_disj\_right}: ($\vee$E) with
($\neg$E) in the left case).

\subsubsection{Rules~3 and~4 of \cref{prop:kit}}
\label{app:kit-r34}

\medskip
\noindent\textbf{\Cref{prop:kit}, rule~3}
(\isn{sgf\_ex.sgr\_RI\_to\_D}).
\vp{classical; an admissible rule of the host}
\emph{Let $D$ be a closed term that is well-formed in \rga's
language, such that for every context $\Delta$:
(i)~if $\Delta \vdash y\NN$ and $\Delta \vdash x\NN$, then
$\Delta \vdash D \cdot y \cdot x \vee \neg(D \cdot y \cdot x)$;
(ii)~if $\Delta \vdash x\NN$, $\Delta \vdash y\NN$ and
$\Delta \vdash D \cdot y \cdot x$, then
$\Delta \vdash \ante(\kc k, x, y)$.
Let $\Gamma$ be well-formed, $\Gamma \vdash \kitW \cdot x$ and
$\Gamma \vdash x\NN$.  Then $\Gamma \vdash \Acc_D \cdot x$.}

\paragraph{Proof.}
By rule~1 at the motive $c(v) \equiv \Acc_D \cdot v$, a term of
\rga's language.  For the step, let $\Delta$ be a well-formed
context that derives every term that $\Gamma$ derives, let $z$ be
well-formed in \rga's language, and let $\Delta \vdash z\NN$ and
$\Delta \vdash \kitB{z}{\lambda v.\,\Acc_D \cdot v}$, the induction
hypothesis.  The goal $\Delta \vdash \Acc_D \cdot z$ follows from
\cref{lem:kit-acc}(1) with $R = D$.  For its supposition, let
$\Delta'$ be a well-formed context that derives every term that
$\Delta$ derives, and let $\Delta' \appentR j\NN$.  Write $P$ for
$D \cdot j \cdot z$.
\begin{center}
\small
\begin{tabular}{@{}rlll@{}}
\toprule
 & judgment & rule & from\\
\midrule
1 & $\Delta' \vdash z\NN$ & $\Delta'$ extends $\Delta$ & \\
2 & $\Delta' \vdash \kitB{z}{\lambda v.\,\Acc_D \cdot v}$
  & $\Delta'$ extends $\Delta$ & \\
3 & $\Delta' \vdash P \vee \neg P$ & (i) at $j$ and $z$ &
  $\Delta' \vdash j\NN$, 1\\
4 & $P, \Delta' \vdash P$ & (hyp) & \\
5 & $P, \Delta' \vdash \ante(\kc k, z, j)$ & (ii), (wk) & 1, 4\\
6 & $P, \Delta' \vdash \Acc_D \cdot j$ & rule~2 at $m = j$, (wk) &
  2, 5\\
7 & $P, \Delta' \vdash \neg P \vee \Acc_D \cdot j$
  & ($\vee$I), right & 6\\
8 & $\neg P, \Delta' \vdash \neg P \vee \Acc_D \cdot j$
  & (hyp), ($\vee$I), left & \\
9 & $\Delta' \vdash \neg P \vee \Acc_D \cdot j$ & ($\vee$E) &
  3, 7, 8\\
\bottomrule
\end{tabular}
\end{center}
The conclusion of line~9 is well-formed in \rga's language, since
$D$, $j$ and $z$ are, so $\Delta' \appentR \neg P \vee
\Acc_D \cdot j$, which is the supposition of
\cref{lem:kit-acc}(1).  The decidedness hypothesis (i) is used in
line~3 only: the unfolded body of the atom is a disjunction, and the
derivation chooses a disjunct by cases on $P$.  Rule (E) enters
through rule~2 in line~6, at the antecedent that hypothesis (ii)
provides.  The fixed-point rule enters through rule~1, at the body
of $\kitW$.

\medskip
\noindent\textbf{\Cref{prop:kit}, rule~4}
(\isn{sgf\_ex.sgr\_D\_to\_RI}).
\vp{classical; an admissible rule of the host}
\emph{Let $D$ be a closed term that is well-formed in \rga's
language, such that for every context $\Delta$: if
$\Delta \vdash x\NN$, $\Delta \vdash y\NN$ and
$\Delta \vdash \ante(\kc k, x, y)$, then
$\Delta \vdash D \cdot y \cdot x$.  Let $\Gamma$ be well-formed,
$\Gamma \vdash \Acc_D \cdot x$ and $\Gamma \vdash x\NN$.  Then
$\Gamma \vdash \kitW \cdot x$.}

\paragraph{Proof.}
By \cref{lem:kit-acc}(2) with $R = D$ at the motive
$c(v) \equiv \kitW \cdot v$, a term of the extended language and not
of \rga's language.  For the step, let $\Delta$ be a well-formed
context that derives every term that $\Gamma$ derives, and let
$\Delta \vdash z\NN$ and
$\Delta \vdash \forall y.\ \neg(D \cdot y \cdot z) \vee
\kitW \cdot y$, the induction hypothesis.  The goal
$\Delta \vdash \kitW \cdot z$ follows from \cref{lem:kit-intro} at
$a = z$.  For its premise, let $i$ be not free in $\Delta$, and let
$\Theta$ be the context $\ante(\kc k, z, v_i),\ v_i\NN,\ \Delta$.
\begin{center}
\small
\begin{tabular}{@{}rlll@{}}
\toprule
 & judgment & rule & from\\
\midrule
1 & $\Theta \vdash \ante(\kc k, z, v_i)$ & (hyp) & \\
2 & $\Theta \vdash v_i\NN$ & (hyp), (wk) & \\
3 & $\Theta \vdash z\NN$ & (wk) & $\Delta \vdash z\NN$\\
4 & $\Theta \vdash D \cdot v_i \cdot z$ & the hypothesis on $D$ &
  3, 2, 1\\
5 & $\Theta \vdash \forall y.\ \neg(D \cdot y \cdot z) \vee
  \kitW \cdot y$ & (wk) & the induction hypothesis\\
6 & $\Theta \vdash \kitW \cdot v_i$ & \cref{lem:kit-acc}(3) &
  5, 4, 2\\
\bottomrule
\end{tabular}
\end{center}
The antecedent in line~1 is well-formed by the bookkeeping condition
of a table (Definition~\ref{def:table}; the assumption
\isn{ante\_W} of \isn{sri\_tab}), since $z$ and $v_i$ are
well-formed.  Rule (I) enters through \cref{lem:kit-intro}.  No
decidedness of $D$ is used: line~6 eliminates the disjunction of the
induction hypothesis against the derived $D \cdot v_i \cdot z$.

\paragraph{The form of the statements.}
The main text says that rule~4 is proved by induction along
$\Acc_D$ in the host.  The induction is the rule of
\cref{lem:kit-acc}(2), the fixed-point rule at the body of \iga's
atom with the motive $\kitW \cdot v$, which is not a term of \iga's
language.  The main text says that rule~3 is proved by rule~1 with
rule~2, the introduction rule of the atom and the decidedness of $D$
in its step; these are \cref{lem:kit-acc}(1) and hypothesis (i).
The label of \cref{prop:kit} in the main text calls the four rules
admissible rules of the host: they are theorems of HOL about
derivability in the host, and each proof above is a derivation in
the host from the derivations that the premises supply.

\subsubsection{The worked example}
\label{app:kit-ex}

\paragraph{The table.}
The predecessor table $\Tpd$ has one constant $\kc{pd}$, with the
code $10$, of arity $2$ and rank $0$, and the antecedent
$\ante(\kc{pd}, x, y) = (S\,y = x)$ (\isn{rga.sgf\_pred\_ante}).
\vp{classical} These data form a table over every order package
whose comparison terms are closed and well-formed
(\isn{rga.sgf\_pred\_tab}), by \cref{prop:scan}: the code $10$ is at
least $10$; a substitution acts on the equation $S\,y = x$ through
its slots; the equation is well-formed when the slots are; and the
constants that occur in the equation are those that occur in the
slots.  The host at $\Tpd$ is taken over the numeral package, and
the data form an instance of the locale \isn{sgf\_ex}
(\isn{rga.sgf\_pred}).  The two derivations below are proved in the
locale \isn{sgf\_ex} under the one further hypothesis that
$\ante(\kc k, x, y)$ is the equation $S\,y = x$, and are then
instantiated at $\Tpd$.  Write $\kitW$ for $\Wri{\kc{pd}}$.

\medskip
\noindent\textbf{Derivation~A}
(\isn{sgf\_ex.sgf\_acc\_W\_zero}, \isn{sgf\_ex.sgf\_acc\_W\_suc},
\isn{sgf\_ex.sgf\_acc\_W\_all}; at $\Tpd$,
\isn{rga.sgfpred\_W\_all}).
\vp{derived, in the host at $\Tpd$}
\emph{$\emptyset \hst{\Tpd} \forall x.\ \kitW \cdot x$.}

\paragraph{Proof.}
The derivation has three parts: the zero case, the successor case,
and number induction.  Both cases are instances of
\cref{lem:kit-intro}, and the lines below derive the premise of that
lemma.  The rules about numbers are rows of \rga: zero is a number
(\isn{kS.ir\_0N}); the successor of a number is a number
(\isn{kS.ir\_suc\_TI}); a successor of a number is not zero
(\isn{kS.ir\_suc\_ne0}); successor is injective
(\isn{kS.ir\_suc\_eqE}); equality is symmetric
(\isn{kS.ir\_eq\_sym}); and equals may be replaced by equals in a
derived term (\isn{kS.ir\_eq\_subs}).

\emph{The zero case}: for a well-formed $\Gamma$,
$\Gamma \vdash \kitW \cdot 0$.  Let $i$ be not free in $\Gamma$ and
let $\Delta$ be the context $S\,v_i = 0,\ v_i\NN,\ \Gamma$; the
first hypothesis is $\ante(\kc{pd}, 0, v_i)$.
\begin{center}
\small
\begin{tabular}{@{}rlll@{}}
\toprule
 & judgment & rule & from\\
\midrule
1 & $\Delta \vdash v_i\NN$ & (hyp), (wk) & \\
2 & $\Delta \vdash \neg(S\,v_i = 0)$
  & a successor is not zero & 1\\
3 & $\Delta \vdash S\,v_i = 0$ & (hyp) & \\
4 & $\Delta \vdash \kitW \cdot v_i$ & ($\neg$E) & 2, 3\\
\bottomrule
\end{tabular}
\end{center}
\Cref{lem:kit-intro} at $a = 0$, with $\Gamma \vdash 0\NN$, gives
$\Gamma \vdash \kitW \cdot 0$.

\emph{The successor case}: for a well-formed $\Gamma$ with
$\Gamma \vdash a\NN$ and $\Gamma \vdash \kitW \cdot a$,
$\Gamma \vdash \kitW \cdot (S\,a)$.  Let $i$ be not free in $\Gamma$
and let $\Delta$ be the context
$S\,v_i = S\,a,\ v_i\NN,\ \Gamma$; the first hypothesis is
$\ante(\kc{pd}, S\,a, v_i)$.
\begin{center}
\small
\begin{tabular}{@{}rlll@{}}
\toprule
 & judgment & rule & from\\
\midrule
1 & $\Delta \vdash S\,v_i = S\,a$ & (hyp) & \\
2 & $\Delta \vdash a = v_i$
  & injectivity of successor, symmetry & 1\\
3 & $\Delta \vdash \kitW \cdot a$ & (wk) &
  $\Gamma \vdash \kitW \cdot a$\\
4 & $\Delta \vdash \kitW \cdot v_i$
  & replacing equals by equals & 2, 3\\
\bottomrule
\end{tabular}
\end{center}
\Cref{lem:kit-intro} at the point $S\,a$, with
$\Gamma \vdash S\,a\NN$, gives $\Gamma \vdash \kitW \cdot (S\,a)$.
Joined with the six lines of the proof of \cref{lem:kit-intro},
these four lines are the eight steps of Derivation~A in the main
text: step~1 there is the slot premise $\Gamma \vdash S\,a\NN$,
steps~2 to~5 are lines~1 to~4 here, and steps~6 to~8 are lines~4
to~6 of the lemma.

\emph{Number induction.}  Let $\Gamma_0$ be the context $v_0\NN$,
and let $i$ be fresh for $\Gamma_0$.  The host's number induction
(\isn{kS.ir\_nat\_ind\_sig}) at the formula $\kitW \cdot v_i$, a
formula of the extended language, has the premises
$\Gamma_0 \vdash \kitW \cdot 0$, which is the zero case at
$\Gamma_0$, and
\[
  v_i\NN,\ \kitW \cdot v_i,\ \Gamma_0 \vdash \kitW \cdot (S\,v_i),
\]
which is the successor case at the context
$v_i\NN,\ \kitW \cdot v_i,\ \Gamma_0$ and at $a = v_i$, both of
whose premises are hypotheses.  With $\Gamma_0 \vdash v_0\NN$ the
rule concludes $\Gamma_0 \vdash \kitW \cdot v_0$, and universal
introduction at the context $v_0\NN$ (\isn{kS.ir\_allI\_open}) gives
$\emptyset \vdash \forall x.\ \kitW \cdot x$.  Derivation~A applies
rule (I) twice, once in each case, and applies neither rule (E) nor
the fixed-point rule.

A companion fact states the instances at numerals,
$\emptyset \vdash \kitW \cdot \bar n$ for every $n$
(\isn{sgf\_ex.sgf\_acc\_W\_num}), by induction on $n$ in HOL from
the two cases.  \vp{classical} That statement is a theorem of HOL
about all numerals; the sentence of Derivation~A is one derivation.

\medskip
\noindent\textbf{Derivation~B}
(\isn{sgf\_ex.sgf\_acc\_C\_step}, \isn{sgf\_ex.sgf\_acc\_TI},
\isn{sgf\_ex.sgf\_acc\_no\_self\_succ}; at $\Tpd$,
\isn{rga.sgfpred\_no\_self\_succ}).
\vp{derived, in the host at $\Tpd$}
\emph{$\emptyset \hst{\Tpd} \forall x.\ \neg(x = S\,x)$.}

\paragraph{Proof.}
Let $c(v) \equiv \neg(v = S\,v)$ (\isn{sgf\_ex.sgf\_accC}), let
$\Gamma_0$ be the context $v_0\NN$, and let $i$ be fresh for $\Gamma_0$.  By
Derivation~A, ($\forall$E) at $v_0$ and a head step,
$\Gamma_0 \vdash \kitW \cdot v_0$ (\isn{sgf\_ex.sgf\_acc\_W\_any}).
The row (Fix$_{\kitW}$) at this motive concludes
$\Gamma_0 \vdash \neg(v_0 = S\,v_0)$ from the step premise below
(\isn{sgf\_ex.sgf\_acc\_TI}), and universal introduction gives the
claim.
For the step premise let $\Delta$ be the context
$v_i\NN,\ \kitB{v_i}{\lambda v.\,c},\ \Gamma_0$, and write $e$ for
the equation $v_i = S\,v_i$; the goal is $\Delta \vdash \neg e$.
Two further rows of \rga are used: an equation between numbers is
decided (\isn{kS.ir\_eqTI}), and a decided term or its negation
holds (\isn{kS.ir\_boolE}).
\begin{center}
\small
\begin{tabular}{@{}rlll@{}}
\toprule
 & judgment & rule & from\\
\midrule
1 & $\Delta \vdash v_i\NN$ & (hyp) & \\
2 & $\Delta \vdash S\,v_i\NN$ & the successor of a number & 1\\
3 & $\Delta \vdash e\BB$ & an equation between numbers & 1, 2\\
4 & $\Delta \vdash e \vee \neg e$ & a decided term & 3\\
5 & $e, \Delta \vdash e$ & (hyp) & \\
6 & $e, \Delta \vdash \forall y.\ \ri{\kc{pd}}{v_i, y}{(\lambda v.\,c) \cdot y}$
  & (hyp), (wk) & \\
7 & $e, \Delta \vdash (\lambda y.\ \ri{\kc{pd}}{v_i, y}{(\lambda v.\,c) \cdot y}) \cdot v_i$
  & ($\forall$E) at $v_i$ & 6, 1\\
8 & $e, \Delta \vdash \ri{\kc{pd}}{v_i, v_i}{(\lambda v.\,c) \cdot v_i}$
  & (conv$^{-}$), $\beta$ & 7\\
9 & $e, \Delta \vdash S\,v_i = v_i$ & symmetry & 5\\
10 & $e, \Delta \vdash (\lambda v.\,c) \cdot v_i$
  & (E) at the slots $v_i, v_i$ & 8, 9\\
11 & $e, \Delta \vdash \neg e$ & (conv$^{-}$), $\beta$ & 10\\
12 & $\neg e, \Delta \vdash \neg e$ & (hyp) & \\
13 & $\Delta \vdash \neg e$ & ($\vee$E) & 4, 11, 12\\
\bottomrule
\end{tabular}
\end{center}
Line~6 is the induction hypothesis $\kitB{v_i}{\lambda v.\,c}$.  The
conclusion of line~9 is the antecedent
$\ante(\kc{pd}, v_i, v_i)$, the second premise of (E) in line~10.
Lines~6 to~11 carry out rule~2 of \cref{prop:kit} at $x = m = v_i$;
the mechanized proof of the step performs the lines directly and
does not cite \isn{sgf\_ex.sgr\_BdE0}.  The lines correspond to the steps of
Derivation~B in the main text as follows: steps~1 and~2 are lines~1
to~4; step~3(a) is line~6; step~3(b) is lines~7 and~8 with the first
$\beta$-conversion; step~3(c) is line~9; step~3(d) is lines~10
and~11 with the second $\beta$-conversion; step~4 is line~12 and
step~5 is line~13.

\paragraph{Connecting $\kitW$ to \iga's atom.}
Let $\kitpred \equiv \lambda y\,x.\ S\,y = x$ (\isn{rga.sgr\_predR}), a
closed term of \rga's language.  The term
$\kitpred \cdot y \cdot x$ reduces to $S\,y = x$ by two head steps
(\isn{rga.sgr\_predR\_step1}, \isn{rga.sgr\_predR\_step2}).  Hence,
at every
context in which $x$ and $y$ are derivably numbers, the host derives
$\kitpred \cdot y \cdot x$ from $S\,y = x$ and conversely, by two
conversions each (\isn{sgf\_ex.sgr\_peq\_to},
\isn{sgf\_ex.sgr\_pto\_eq}),
and derives
$\kitpred \cdot y \cdot x \vee \neg(\kitpred \cdot y \cdot x)$
(\isn{sgf\_ex.sgr\_pdec}): the equation $S\,y = x$ is decided, and in each
case of the equation the two conversions, or their forms under a
negation (\isn{kS.ir\_conv\_neg}), give the corresponding disjunct.
So $D = \kitpred$ meets the hypotheses of rules~3 and~4 at a table
whose antecedent is $S\,y = x$.

\medskip
\noindent\textbf{The equivalence and the accessibility sentence}
(\isn{sgf\_ex.sgr\_pW\_iff\_acc}, \isn{sgf\_ex.sgr\_pacc\_all}; at
$\Tpd$, \isn{rga.sgr\_pred\_W\_iff\_acc},
\isn{rga.sgr\_pred\_acc\_all}).
\vp{classical; admissible rules of the host at $\Tpd$}
\emph{For every well-formed $\Gamma$ with
$\Gamma \hst{\Tpd} x\NN$: $\Gamma \hst{\Tpd} \kitW \cdot x$ if and
only if $\Gamma \hst{\Tpd} \Acc_{\kitpred} \cdot x$.}
\vp{derived, in the host at $\Tpd$}
\emph{$\emptyset \hst{\Tpd} \forall x.\ \Acc_{\kitpred} \cdot x$.}

\paragraph{Proof.}
The equivalence is rule~3 from left to right and rule~4 from right
to left, at $D = \kitpred$.  For the sentence, the universal
introduction in extension form (\isn{kS.sgv\_wpI\_allW}; the form
for the unrestricted entailment of the universal introduction
\isn{sgf\_hostG.sgv\_wpI\_allR} used in the proof of
\cref{lem:kit-acc}(1)) reduces the
claim to $\Delta \vdash \Acc_{\kitpred} \cdot j$ at every
well-formed $\Delta$ and every $j$ with $\Delta \vdash j\NN$.
Derivation~A, weakened to $\Delta$, and ($\forall$E) at $j$ give
$\Delta \vdash \kitW \cdot j$, and the equivalence at $\Delta$ and
$j$ gives the goal.  The derivation of the accessibility sentence so
obtained contains Derivation~A and one application of rule~3, hence
one application of the fixed-point rule at the body of $\kitW$.

\paragraph{Soundness and consistency at $\Tpd$.}
The numeral package is valued, so \cref{thm:sound} applies to the
host at $\Tpd$: the host does not derive $0 = 1$ from no hypothesis
(\isn{rga.sgfpred\_consistent}), and each $\kitW \cdot \bar n$ is
true in the host's certificate evaluation
(\isn{rga.sgfpred\_W\_true}, from the instances at numerals).  This paragraph is the only place of the section that
uses a valued package.

\subsubsection{What is not shown}
\label{app:kit-not}

\begin{itemize}
\item The four rules are proved for a constant of arity $2$ whose
  first slot is the point and whose second slot is the predecessor,
  and for the body $\kitB{x}{w}$.  The section does not treat the
  derivations of \S\ref{sec:four}, which follow the pattern at their
  own tables.
\item Rules~3 and~4 ask their conditions on $D$ at every context.
  The section states no form of the rules whose conditions are asked
  at well-formed contexts only, or at the extensions of $\Gamma$
  only.
\item The example shows how the rules are used.  The section does
  not compare the host at $\Tpd$ with \iga: whether \iga derives the
  accessibility sentence along $\kitpred$ is not stated in the
  mechanization, in either direction.
\item \Cref{thm:decided} and part~1 of \cref{thm:saturated} are not
  applied to the derivations of this section.  The derivation of the
  accessibility sentence applies the fixed-point rule at the body of
  $\kitW$, which is outside \iga's grammar; the mechanization states
  the saturation property for the derivation of
  $\neg(0 = S\,0)$ of \S\ref{sec:rfix} and not for the derivations
  of this section.
\item The imported facts about \iga's atom
  (\isn{rga.acc\_unfoldI}, \isn{rga.acc\_as\_gfix},
  \isn{rga.pos\_accPhi}, \isn{rga.closed\_accPhi}) and the rows of
  \rga are cited and not proved here.
\item Whether the fixed-point rule is admissible from number
  induction at $\Tpd$ is argued in the development's notes and not
  proved.
\end{itemize}

\providecommand{\vebR}{\mathrel{\Vdash}}            %
\providecommand{\vebRC}[2]{\mathrm{RC}(#1,#2)}             %
\providecommand{\vebRCs}[1]{\mathrm{RC}^{\kc V}(#1)}       %
\providecommand{\vebRCall}[1]{\mathrm{RC}^{\vee}(#1)}      %
\providecommand{\vebmL}[2]{\mathrm{mL}(#1,#2)}             %
\providecommand{\vebPA}[2]{\mathrm{PA}(#1,#2)}             %
\providecommand{\vebrk}{\mathrm{rk}_{\kc V}}               %
\providecommand{\vebacc}[1]{\Acc_{\ltv}\cdot #1}           %

\subsection{The Veblen theorem}
\label{app:veb}

This section proves \cref{thm:veblen}.  Part~1 is a derivation in
the host.  The section gives the derivation at the level of its
lemmas, and gives in full, as numbered lines, the one lemma in which
the rule-implication occurs.  Part~2 is a theorem about \iga that
the development imports; the section states exactly which facts are
imported and transcribes none of their proofs.

The mechanized proof of part~1 has four layers, and the section
follows them.
\begin{enumerate}
\item A \emph{generic host}: any host whose entailment is closed
  under \iga's fixed-point rule at bodies of \iga's grammar.  The
  host with the full fixed-point rule and the restricted host of
  \cref{def:decides} are both instances
  (\S\ref{app:veb-iface}).
\item A \emph{factorization}: in every calculus with \iga's
  fixed-point rule, the well-foundedness sentence follows from one
  rule about principal codes, called RCacc below
  (\cref{lem:veb-factor}).
\item The \emph{general principal step}, a derivation in the generic
  host that contains no rule-implication (\cref{lem:veb-lgen}).
\item The derivation of RCacc in a generic host that has a constant
  with the antecedent of $\kc V$ (\cref{lem:veb-rcs,lem:veb-rc}).
  The rule-implication occurs here and nowhere else.
\end{enumerate}

\subsubsection{The notation kit: what is imported}
\label{app:veb-kit}

The Veblen notation, its codes and the internal facts about them
come from the \iga development (theory \isn{IGA\_Veblen}) and from
the theory \isn{GVeblen} of the development of the omega-grounded
systems.  The proofs of these facts are not transcribed.  The
section uses the following vocabulary; each item is a closed term of
\rga, or a formula of \rga built from the displayed terms.
\begin{itemize}
\item $V\cdot x$: ``$x$ is a valid code'' (\isn{rga.vV}).  A code
  has one of three \emph{shapes}: zero (\isn{rga.vIsZ}), principal
  (\isn{rga.vIsP}) or sum (\isn{rga.vIsS}).  A principal code $x$
  has two \emph{fields} $F_1 x$ and $F_2 x$ (\isn{rga.vF1},
  \isn{rga.vF2}); it is a code of $\varphi(F_1 x, F_2 x)$.  A sum
  code $x$ has a \emph{head} $F_1 x$, its largest summand.
\item $w \ltv x$: the order on valid codes, the conjunction of
  $V \cdot w$, $V \cdot x$ and the comparison of the codes $w$ and
  $x$ (\isn{rga.vOp}, \isn{rga.vLt}).  ``$w$ is below $x$'' means
  the comparison alone.  $\vebacc{x}$ is \iga's accessibility atom of
  this order at $x$ (\isn{rga.vAcc}, which is \isn{rga.trmAcc} applied
  to \isn{rga.vOp}).
\item $\vebrk\,x$: the rank of the code $x$, a number
  (\isn{rga.vRk}).  The fields and the head of a code have smaller
  rank than the code.  $<$ on ranks is the comparison term of the
  numbers (\isn{rga.ltOp}).
\item The well-foundedness sentence
  $\WF(\ltv) \equiv \forall x.\ \neg(x\NN) \vee \vebacc{x}$
  (the term \isn{trmWF trmNatD vOp} of the context \isn{rga}).
\end{itemize}
The motives of the inductions are the following formulas of \rga
(\isn{rga.rP}, \isn{rga.pB}, \isn{rga.RC}, \isn{rga.mL},
\isn{rga.PA}, \isn{rga.RCall}, \isn{rga.rkAll}).
\begin{align*}
  \mathrm{rP}(c,d,x) &\;\equiv\; V\cdot x \wedge x \text{ is principal}
       \wedge F_1 x = c \wedge F_2 x = d\\
  \mathrm{pB}(x,p) &\;\equiv\; V\cdot p \wedge p \text{ is principal}
       \wedge p \text{ is below } x \text{ in the comparison of codes}\\
  \vebRC{c}{d} &\;\equiv\; \forall x.\ \neg\,\mathrm{rP}(c,d,x) \vee \vebacc{x}\\
  \vebmL{c}{d} &\;\equiv\; \vebacc{d} \wedge \vebRC{c}{d}\\
  \vebPA{x}{s} &\;\equiv\; \forall p.\ \neg(\vebrk\,p = s) \vee
       \bigl(\neg\,\mathrm{pB}(x,p) \vee \vebacc{p}\bigr)\\
  \vebRCall{c} &\;\equiv\; \forall e.\ \neg\,\vebacc{e} \vee \vebRC{c}{e}\\
  \mathrm{rkAll}(r) &\;\equiv\; \forall u.\ \neg(\vebrk\,u = r) \vee \vebacc{u}
\end{align*}
So $\vebRC{c}{d}$ reads ``every valid principal code with the fields
$c$ and $d$ is accessible'', and $\vebPA{x}{s}$ reads ``every valid
principal code of rank $s$ below $x$ is accessible''.

The \iga development proves the facts about codes for \iga's
entailment (context \isn{gi} of the theory \isn{IGA\_Veblen}).  The
theory \isn{GVeblen} carries them, under the same names, to
\emph{every calculus with \iga's fixed-point rule}: a locale
(\isn{gcalc\_gfix}) whose parameter is an entailment relation and
whose assumptions are the rules of \rga and \iga's fixed-point rule
as closure conditions on that relation.
\vp{classical; admissible rules of every such calculus} For such a
relation $\vdash$ the facts say that $\vdash$ derives certain
judgments from others.  The ones that the proofs below name are
these; each is cited with its name in the locale \isn{gcalc\_gfix},
and none is re-proved here.
\begin{itemize}
\item The readers of the motives: from $\mathrm{rP}(c,d,x)$ its four
  conjuncts (\isn{gcalc\_gfix.vk\_rP\_D}) and back (\isn{gcalc\_gfix.vk\_rP\_I}); the same
  for $\mathrm{pB}$ (\isn{gcalc\_gfix.vk\_pB\_D}, \isn{gcalc\_gfix.vk\_pB\_I}); from
  $\vebRC{c}{d}$ and $\mathrm{rP}(c,d,x)$ infer $\vebacc{x}$
  (\isn{gcalc\_gfix.vk\_RC\_E}); from $\vebPA{x}{s}$, $\vebrk\,p = s$ and
  $\mathrm{pB}(x,p)$ infer $\vebacc{p}$ (\isn{gcalc\_gfix.vk\_PA\_E}); from
  $\vebacc{x}$ and $w \ltv x$ infer $\vebacc{w}$ (\isn{gcalc\_gfix.vk\_acc\_E});
  from $w \ltv x$ its three conjuncts, and back
  (\isn{gcalc\_gfix.vk\_Op\_E}, \isn{gcalc\_gfix.vk\_Op\_I}).
\item Validity passes to parts: the fields of a valid principal code
  are valid (\isn{gcalc\_gfix.vk\_V\_P}), and so is the head of a valid sum code
  (\isn{gcalc\_gfix.vk\_V\_S}).  Ranks and fields are numbers (\isn{gcalc\_gfix.vk\_RkN},
  \isn{gcalc\_gfix.vk\_F1N}, \isn{gcalc\_gfix.vk\_F2N}).
\item The comparison of two principal codes (\isn{gcalc\_gfix.vk\_lt\_PP}): if
  $p'$ and $x$ are valid principal codes and $p'$ is below $x$, then
  one of three cases holds:
  \begin{enumerate}
  \item[(i)] $F_1 p'$ is below $F_1 x$, and $F_2 p'$ is below $x$;
  \item[(ii)] $F_1 p' = F_1 x$, and $F_2 p'$ is below $F_2 x$;
  \item[(iii)] $p'$ is below $F_2 x$.
  \end{enumerate}
  The head of a sum code below a principal code is below that code
  (\isn{gcalc\_gfix.vk\_lt\_SP}).  A part of a code $e$ has rank below the rank
  of $e$, and the order of ranks is transitive
  (\isn{gcalc\_gfix.vk\_lt\_trans\_rk}, \isn{gcalc\_gfix.g\_ltOp\_trans}).
\item A valid sum code is accessible when its head is a valid,
  accessible principal code (\isn{gcalc\_gfix.vk\_K\_at}); a code of shape zero
  is accessible (\isn{gcalc\_gfix.vk\_acc\_Z}).
\end{itemize}
Two derived rules of such a calculus are also imported: fixed-point
induction along an accessibility atom at a context without
extension (\isn{gcalc\_gfix.gi\_TI}), and the instance of an induction
hypothesis (\isn{gcalc\_gfix.g\_IH}: from
$\forall y.\ \neg(y \prec z) \vee c(y)$, $y\NN$ and $y \prec z$
infer $c(y)$).

\subsubsection{The generic host and its restricted entailment}
\label{app:veb-iface}

Let a host be given: a table, a bound list, and an extra rule
(\S\ref{sec:host}); write $\vdash$ for its entailment.  Contexts and
conclusions of $\vdash$ are terms of the extended language, in which
the table constants occur.  The imported facts of
\S\ref{app:veb-kit} speak of calculi over \rga's language.  The
bridge is the \emph{restricted entailment} of the host
(\isn{sri\_host.sgv\_entR}):
\[
  \Gamma \vebR c
  \quad\text{if and only if}\quad
  \Gamma \vdash c \ \text{ and } c \text{ is a well-formed term of \rga}.
\]
The restriction is on the conclusion only.  The context $\Gamma$
may contain formulas of the extended language, rule-implications
included.

A host is \emph{generic} here when its entailment is closed under
\iga's fixed-point rule at bodies of \iga's grammar and motives of
the extended language (locale \isn{sgf\_hostG}; the closure
condition is its one assumption \isn{sgf\_hostG.sgv\_ir\_gfix\_iga}).  In the
notation of \S\ref{sec:gfix}, with $\Phi$ a well-formed body of
\rga in \iga's positivity grammar, $G_\Phi$ its fixed point and
$c$ a motive of the extended language, the condition reads: from
\[
  \Gamma \vdash G_\Phi \cdot x,
  \qquad
  i\NN,\ \Phi[\lambda c](i),\ \Gamma \vdash c(i),
  \qquad
  \Gamma \vdash x\NN,
\]
with $i$ a variable that is not free in $\Gamma$, $c$ or $\Phi$,
infer $\Gamma \vdash c(x)$.  Here $\Phi[\lambda c](i)$ is the body
with the motive put for the recursion variable, at the point $i$.

\begin{lem}[\isn{sri\_host.sgv\_gcalc},
\isn{sgf\_hostG.sgv\_gcalc\_gfix}, \isn{sgf\_hostG.sgv\_iga\_incl},
\isn{rga.sgv\_iga\_incl\_tab}]
\label{lem:veb-iface}
\vp{classical}
\begin{enumerate}
\item At every host, the restricted entailment $\vebR$ satisfies the
  closure conditions of the rules of \rga.
\item At every generic host, $\vebR$ also satisfies the closure
  condition of \iga's fixed-point rule.  So every theorem about
  calculi with \iga's fixed-point rule holds of $\vebR$.
\item At every generic host, every judgment of \iga is a judgment of
  the host: $\Gamma \igad c$ implies $\Gamma \vdash c$.
\item The host with the full fixed-point rule, at every table and
  every bound list, is generic.  Hence (3) holds for it.
\end{enumerate}
\end{lem}

\paragraph{Proof.}
(1) Each rule of \rga is a row of the host's step relation, or one
of the twelve rows that the host restates over the extended language
(\S\ref{sec:rows}).  A row of \rga whose side condition asks for a
well-formed term of \rga is applied at such a term.  The conclusion
of each rule is a well-formed term of \rga whenever the terms that
the rule's closure condition names are; checking this for each rule
is bookkeeping.

(2) The closure condition of \iga's fixed-point rule for $\vebR$
has a motive $c$ that is a well-formed term of \rga.  Such a term
is a term of the extended language, so the condition is the
assumption \isn{sgv\_ir\_gfix\_iga} of the locale \isn{sgf\_hostG} at this motive.  The conclusion
$c(x)$ is a well-formed term of \rga because $c$ and $x$ are.

(3) The imported embedding theorem (\isn{gcalc\_gfix.gi\_embed})
says: every calculus with \iga's fixed-point rule contains \iga's
entailment.  Its proof is an induction over \iga's proof lists and
is not transcribed.  By (2) it applies to $\vebR$, and
$\Gamma \vebR c$ implies $\Gamma \vdash c$.

(4) The full fixed-point rule is a rule of that host
(\isn{sgf\_host.sgf\_ir\_gfix}), and a body in \iga's grammar is a
body of the full grammar (\isn{sri\_tab.sgf\_iga\_pos\_incl}; the
operators $G_\Phi$ and $\Phi[\cdot]$ of the two developments are
the same terms, \isn{rga.sgv\_Gfix\_eq}, \isn{rga.sgv\_asub\_eq}).
So the assumption of the generic host holds
(a sublocale declaration, \isn{sgf\_host} in \isn{sgf\_hostG}).
The fact \isn{rga.sgv\_iga\_incl\_tab} is (3) for this host, stated
for every table and every bound list.
\qed

\medskip
The mechanized proof of the inclusion in \cref{lem:veb-iface}(3)
does not pass through \cref{thm:empty}.  The body says that
judgments of \iga ``are carried into the host by \cref{thm:empty}'';
the two routes prove the same inclusion, and the appendix follows
the mechanized one.

The imported derived rules of \S\ref{app:veb-kit} are stated for
steps at the \emph{same} context.  The proofs below apply an
induction at a context $\Gamma$ and carry out its step at contexts
that \emph{extend} $\Gamma$: a context $\Delta$ extends $\Gamma$
when $\Delta$ is well-formed in the extended language and derives
every formula that $\Gamma$ derives (the second condition is
\isn{sgf\_hostG.sgv\_ext}; the first is a separate premise of each
lemma).
Extension is what the eigenvariable rules produce, and the extended
contexts contain rule-implications in \S\ref{app:veb-line}.  The
development therefore re-proves the derived rules in this form.

\begin{lem}[\isn{sgf\_hostG.sgv\_TI},
\isn{sgf\_hostG.sgv\_TI\_R}, \isn{sgf\_hostG.sgv\_relTI\_R},
\isn{sgf\_hostG.sgv\_acc\_intro}, \isn{gcalc\_sig\_beta.sgv\_wpI\_allW}]
\label{lem:veb-ti}
\vp{classical; admissible rules of every generic host}
Let $\Gamma$ be well-formed in the extended language, and $R$ a
closed, well-formed order term of \rga.
\begin{enumerate}
\item \emph{Induction along an accessibility atom, at a motive of
  the extended language.}  Let $c$ be a motive of the extended
  language.  From $\Gamma \vdash \Acc_R \cdot x$ and
  $\Gamma \vdash x\NN$, and from the step
  \[
    \Delta \vdash z\NN
    \ \text{ and }\
    \Delta \vdash \forall y.\ \neg(R\,y\,z) \vee c(y)
    \quad\text{imply}\quad
    \Delta \vdash c(z)
  \]
  for every $\Delta$ that extends $\Gamma$ and every well-formed
  term $z$ of \rga, infer $\Gamma \vdash c(x)$.
\item The same rule for $\vebR$ at a motive of \rga
  (\isn{sgf\_hostG.sgv\_TI\_R}), and its relative form: if
  $\emptyset \vebR \forall x.\ \Acc_R \cdot x$, then the step alone
  yields $\Gamma \vebR \forall x.\ c(x)$ (\isn{sgf\_hostG.sgv\_relTI\_R}).
\item \emph{Introduction of accessibility}: let $x$ be a well-formed term of \rga; if every $\Delta$ that
  extends $\Gamma$ and every $j$ with $\Delta \vebR j\NN$ satisfy
  $\Delta \vebR \neg(R\,j\,x) \vee \Acc_R \cdot j$, then
  $\Gamma \vebR \Acc_R \cdot x$.
\item \emph{Introduction of a universal} in the extension form of
  \S\ref{app:pf-ctl-rows}, with the instance term $j$ a well-formed
  term of \rga, at a body of the extended language
  (\isn{gcalc\_sig\_beta.sgv\_wpI\_allW}).
\end{enumerate}
\end{lem}

\paragraph{Proof.}
(1) The atom $\Acc_R$ is the fixed point of \iga's accessibility
body $\Phi_R(X, x) \equiv \forall y.\ \neg(R\,y\,x) \vee X\cdot y$,
a body of \iga's grammar.  The assumption of the generic host at
$\Phi_R$ and the motive $c$ has the step premise
$i\NN,\ \Phi_R[\lambda c](i),\ \Gamma \vdash c(i)$ at a fresh
variable $i$.  The formula $\Phi_R[\lambda c](i)$ is
$\forall y.\ \neg(R\,y\,i) \vee (\lambda c)\cdot y$, whose redex lies
under the binder.  From it the formula
$\forall y.\ \neg(R\,y\,i) \vee c(y)$ is derived by instantiating the
universal at a fresh variable, one head step in the right disjunct
and the introduction of the universal
(\isn{sgf\_hostG.sgv\_ir\_gi}).  The step of the lemma at
$\Delta := i\NN,\ \forall y.\ \neg(R\,y\,i) \vee c(y),\ \Gamma$,
which extends $\Gamma$, and $z := i$ gives $\Delta \vdash c(i)$, and
a cut against the derived formula gives the premise.  (2) is (1) read through $\vebR$; the relative form introduces the universal at a fresh variable $j$, weakens the hypothesis into the context, instantiates it at $j$ and applies the first form.  The
order of the numbers has that hypothesis
(\isn{sgf\_hostG.sgv\_acc\_all\_ltOp}, from the imported facts
\isn{gcalc\_gfix.gi\_acc\_all\_of\_WF} and
\isn{gcalc\_gfix.gi\_WF\_omega} at $\vebR$).  (3) folds the fixed
point once and introduces the universal by (4).  (4) is
proved once for every calculus over an extended language (locale
\isn{gcalc\_sig\_beta}), from the eigenvariable row and the
substitution row; its proof is three lines: the eigenvariable form of universal
introduction reduces the goal to the body at a fresh variable, which
is a well-formed term of \rga, and the hypothesis gives it there.
\qed

\medskip
Four facts of \S\ref{app:veb-kit} are re-proved at $\vebR$ with
extension contexts, with the texts of their originals: the case
split on the shape of a code (\isn{sgf\_hostG.sgv\_shape\_cases}),
the introduction of accessibility at a code
(\isn{sgf\_hostG.sgv\_acc\_I}), and the introduction rules of the motives $\vebRC{c}{d}$ and
$\vebPA{x}{s}$ (\isn{sgf\_hostG.sgv\_RC\_I},
\isn{sgf\_hostG.sgv\_PA\_I}; each is \cref{lem:veb-ti}(4) followed
by the introduction of a disjunction from a hypothetical
derivation, at the decided formulas $\mathrm{rP}$, $\mathrm{pB}$
and the equation of ranks), and \isn{gcalc\_gfix.vk\_acc\_Z}, \isn{gcalc\_gfix.vk\_K\_at}
(\isn{sgf\_hostG.sgv\_acc\_Z}, \isn{sgf\_hostG.sgv\_K\_at}; each is
the imported fact at a well-formed context of \rga, followed by a
cut).

\subsubsection{From the principal step to well-foundedness}
\label{app:veb-factor}

\begin{lem}[\isn{gcalc\_gfix.sgv\_WF\_gamma0\_of\_RCacc}]
\label{lem:veb-factor}
\vp{classical}
Let $\vdash$ be a calculus with \iga's fixed-point rule that is
closed under the rule
\[
  \text{(RCacc)}\qquad
  \text{from } \Gamma \vdash c\NN,\ \Gamma \vdash d\NN,\
  \Gamma \vdash \vebacc{c},\ \Gamma \vdash \vebacc{d}
  \ \text{ infer }\ \Gamma \vdash \vebRC{c}{d}
\]
at every well-formed context $\Gamma$ of \rga.  Then
$\emptyset \vdash \WF(\ltv)$.
\end{lem}

\paragraph{Proof.}
All judgments are judgments of $\vdash$.

\emph{Step 1: $\emptyset \vdash \forall r.\ \mathrm{rkAll}(r)$.}
The proof is by the relative induction along the order of the
numbers on the rank $r$ (the imported rule
\isn{gcalc\_gfix.giRelTI\_D} at
\isn{gcalc\_gfix.gi\_relTI\_ltOp}).  In the step, a context
$\Theta$ and a number $r$ are given with the induction hypothesis
$\mathrm{rkAll}(r')$ for every $r' < r$.

(1a) Every code $u$ with $\vebrk\,u < r$ is accessible: instantiate
the induction hypothesis at $\vebrk\,u$, then at $u$, and discharge
the disjunct $\neg(\vebrk\,u = \vebrk\,u)$ by reflexivity.

(1b) To derive $\mathrm{rkAll}(r)$, introduce the universal at a
fresh $x$ and split on the decided equation $\vebrk\,x = r$.  If
the equation is refuted, the left disjunct holds.  Otherwise assume
$\vebrk\,x = r$.

(1c) Split on the decided atom $V\cdot x$ (\isn{gcalc\_gfix.vk\_V\_B}).  If
$x$ is not valid, use the introduction rule of accessibility
(\isn{gcalc\_gfix.vk\_acc\_I}): for every $w$ with $w \ltv x$ the goal is
$\vebacc{w}$.  The second conjunct of $w \ltv x$ is $V \cdot x$
(\isn{gcalc\_gfix.vk\_Op\_E}), against the hypothesis $\neg(V \cdot x)$ of the
case, and explosion (\isn{gcalc\_gfix.g\_contra}) gives $\vebacc{w}$.  If $x$
is valid, split on its shape (\isn{gcalc\_gfix.vk\_shape\_cases}).
\begin{itemize}
\item \emph{Zero}: $x$ is accessible by \isn{gcalc\_gfix.vk\_acc\_Z}.
\item \emph{Principal}: let $c := F_1 x$ and $d := F_2 x$.  Both
  are numbers, both are valid, and both have rank below
  $\vebrk\,x = r$ (\isn{gcalc\_gfix.vk\_lt\_trans\_rk}, with the reader
  \isn{gcalc\_gfix.vk\_Gd\_D} of the guard of a valid principal code).  By (1a),
  $\vebacc{c}$ and $\vebacc{d}$.  The rule (RCacc) at $(c, d)$
  gives $\vebRC{c}{d}$.  Since $\mathrm{rP}(c,d,x)$ holds
  (\isn{gcalc\_gfix.vk\_rP\_I}), \isn{gcalc\_gfix.vk\_RC\_E} gives $\vebacc{x}$.
\item \emph{Sum}: the head $F_1 x$ is a valid principal code of
  rank below $r$, so it is accessible by (1a), and \isn{gcalc\_gfix.vk\_K\_at}
  gives $\vebacc{x}$.
\end{itemize}

\emph{Step 2.}  To derive $\WF(\ltv)$, introduce the universal at a
fresh $x$, instantiate step~1 at $\vebrk\,x$ and then at $x$, and
discharge $\neg(\vebrk\,x = \vebrk\,x)$ by reflexivity.  This gives
$\vebacc{x}$, the right disjunct of the body of $\WF(\ltv)$.
\qed

\paragraph{Relation to the imported theorem.}
The \iga development has a conditional theorem
(\isn{gi.gi\_WF\_gamma0\_of\_bivalence}): \emph{if} \iga's
entailment is closed under the bivalence rule for $\Acc_{\ltv}$,
then \iga derives $\WF(\ltv)$ from no hypothesis.  \iga's
entailment is not closed under that rule
(\isn{gi.gi\_not\_AccBiv}), so the theorem is not a derivation that
\iga has.  The theory \isn{GVeblen} replays its proof for every
calculus: \isn{gcalc\_gfix.g\_WF\_gamma0\_of\_accbiv} says that
every calculus with \iga's fixed-point rule \emph{and the bivalence
rule for $\Acc_{\ltv}$} derives $\WF(\ltv)$ from no hypothesis.
The proof text of this theorem is the text of
steps~1 and~2 above with one difference: in the principal case it
obtains $\vebRC{c}{d}$ from $\vebRCall{c}$, by an instance at $d$
and a disjunctive syllogism with $\vebacc{d}$, and it obtains
$\vebRCall{c}$ from a lemma (\isn{gcalc\_gfix.vk\_RCall\_main})
that uses the bivalence rule.  That lemma is the only place where
the proof of \isn{gcalc\_gfix.g\_WF\_gamma0\_of\_accbiv} uses the bivalence
rule.  \Cref{lem:veb-factor} is that proof text with this one line
replaced by the hypothesis (RCacc).  The bivalence rule yields
(RCacc) (\isn{gcalc\_gfix.sgv\_RCacc\_of\_accbiv}), so the imported
theorem is an instance of the lemma.  \iga does not have the rule
(RCacc) at well-formed contexts: \cref{lem:veb-factor} and part~2
of the theorem exclude it (\isn{gi.sgv\_gi\_not\_RCacc}).

\subsubsection{The general principal step}
\label{app:veb-lgen}

\begin{lem}[\isn{sgf\_hostG.sgv\_LgenR};
in the form with $\vdash$, \isn{sgf\_hostG.sgv\_Lgen}]
\label{lem:veb-lgen}
\vp{classical; an admissible rule of every generic host}
Let $\Gamma$ be well-formed in the extended language, with
$\Gamma \vebR c\NN$, $\Gamma \vebR d\NN$ and
$\Gamma \vebR \vebacc{d}$.  Suppose that for every $\Delta$ that
extends $\Gamma$ and all $c'$, $e'$,
\[
  \text{(IH$_c$)}\qquad
  \Delta \vebR c'\NN,\quad \Delta \vebR c' \ltv c,\quad
  \Delta \vebR e'\NN,\quad \Delta \vebR \vebacc{e'}
  \quad\text{imply}\quad
  \Delta \vebR \vebRC{c'}{e'} .
\]
Then $\Gamma \vebR \vebRC{c}{d}$.
\end{lem}

In words: if the function $\varphi(c', \cdot)$ carries accessible
codes to accessible codes for every $c'$ below $c$, then
$\varphi(c, d)$ is accessible for the accessible $d$.  The proof is
the classical argument for the Veblen function, organized as a main
induction on $d$, a side induction on ranks, and the comparison of
principal codes.  No rule-implication occurs in the statement or in
the proof.  The proof text is the text of the lemma
\isn{gcalc\_gfix.vk\_Lgen} of \isn{GVeblen}, with the derived rules
of \cref{lem:veb-ti} in place of their originals and the imported
facts of \S\ref{app:veb-kit} taken at $\vebR$, which
\cref{lem:veb-iface}(2) permits.

\paragraph{Proof.}
All judgments are judgments of $\vebR$.

\emph{Step 1: $\Gamma \vebR \vebmL{c}{d}$.}  Apply the induction
of \cref{lem:veb-ti}(2) along $\vebacc{d}$ at the motive
$\vebmL{c}{\cdot}$.  In its step, a context $\Delta_1$ that extends
$\Gamma$ and a number $z$ are given with the induction hypothesis
\[
  \text{(IH$_d$)}\qquad \vebmL{c}{y} \text{ for every } y \ltv z ,
\]
used through \isn{gcalc\_gfix.g\_IH}.  The step derives the two conjuncts of
$\vebmL{c}{z}$.

\emph{Step 2: $\vebacc{z}$.}  By the introduction of accessibility
for $\ltv$ (\isn{sgf\_hostG.sgv\_acc\_I}): every $j \ltv z$ is
accessible, by the first conjunct of (IH$_d$) at $j$.

\emph{Step 3: $\vebRC{c}{z}$.}  By \isn{sgf\_hostG.sgv\_RC\_I}, let $x$ be a
number with $\mathrm{rP}(c,z,x)$, at a context that extends
$\Delta_1$; the goal is $\vebacc{x}$.  From $\mathrm{rP}$:
$x$ is a valid principal code with $F_1 x = c$ and $F_2 x = z$
(\isn{gcalc\_gfix.vk\_rP\_D}), hence $c$ and $z$ are valid (\isn{gcalc\_gfix.vk\_V\_P},
with a transport along the two equations).

\emph{(3a) $\forall s.\ \vebPA{x}{s}$.}  By the relative induction
of \cref{lem:veb-ti}(2) along the order of the numbers on the rank
$s$.  In its step, the induction hypothesis is $\vebPA{x}{s'}$ for
every $s' < s$, and by \isn{sgf\_hostG.sgv\_PA\_I} a number $p'$ is given with
$\vebrk\,p' = s$ and $\mathrm{pB}(x, p')$: $p'$ is a valid
principal code below $x$ (\isn{gcalc\_gfix.vk\_pB\_D}).  The goal is
$\vebacc{p'}$.

First, an auxiliary fact \emph{(below)}: every valid code $e$ below
$x$ with $\vebrk\,e < s$ is accessible.  Split on the shape of $e$
(\isn{sgf\_hostG.sgv\_shape\_cases}).  If $e$ has shape zero, use
\isn{sgf\_hostG.sgv\_acc\_Z}.  If $e$ is principal, the induction hypothesis
at $\vebrk\,e$ gives $\vebPA{x}{\vebrk\,e}$, and \isn{gcalc\_gfix.vk\_PA\_E}
gives $\vebacc{e}$.  If $e$ is a sum with head $h$, then $h$ is
below $x$ (\isn{gcalc\_gfix.vk\_lt\_SP}) and $\vebrk\,h < s$
(\isn{gcalc\_gfix.g\_ltOp\_trans}); the induction hypothesis at $\vebrk\,h$ and
\isn{gcalc\_gfix.vk\_PA\_E} give $\vebacc{h}$, and \isn{sgf\_hostG.sgv\_K\_at} gives
$\vebacc{e}$.

Now compare the principal codes $p'$ and $x$ (\isn{gcalc\_gfix.vk\_lt\_PP}),
writing $c' := F_1 p'$ and $e := F_2 p'$, and recall $F_1 x = c$,
$F_2 x = z$.
\begin{enumerate}
\item[(i)] $c'$ is below $c$, and $e$ is below $x$.  The rank of
  $e$ is below $\vebrk\,p' = s$ (\isn{gcalc\_gfix.vk\_lt\_trans\_rk}), so $e$
  is accessible by \emph{(below)}.  Also $c' \ltv c$
  (\isn{gcalc\_gfix.vk\_Op\_I}).  The hypothesis (IH$_c$) at $(c', e)$ gives
  $\vebRC{c'}{e}$, and \isn{gcalc\_gfix.vk\_RC\_E} at $p'$ gives $\vebacc{p'}$.
\item[(ii)] $c' = c$, and $e$ is below $z$.  Then $e \ltv z$, and
  (IH$_d$) at $e$ gives $\vebmL{c}{e}$, whose second conjunct is
  $\vebRC{c}{e}$.  With $c' = c$, \isn{gcalc\_gfix.vk\_RC\_E} at $p'$ gives
  $\vebacc{p'}$.
\item[(iii)] $p'$ is below $z$.  Then $p' \ltv z$, and
  \isn{gcalc\_gfix.vk\_acc\_E} at step~2 gives $\vebacc{p'}$.
\end{enumerate}

\emph{(3b) $\vebacc{x}$.}  By \isn{sgf\_hostG.sgv\_acc\_I}, let $w \ltv x$;
then $w$ is valid and below $x$ (\isn{gcalc\_gfix.vk\_Op\_E}).  Split on the
shape of $w$.  If $w$ has shape zero, use \isn{sgf\_hostG.sgv\_acc\_Z}.  If
$w$ is principal, (3a) at $\vebrk\,w$ and \isn{gcalc\_gfix.vk\_PA\_E} with
$\mathrm{pB}(x, w)$ give $\vebacc{w}$.  If $w$ is a sum with head
$h$, then $h$ is a valid principal code below $x$, so (3a) at
$\vebrk\,h$ gives $\vebacc{h}$, and \isn{sgf\_hostG.sgv\_K\_at} gives
$\vebacc{w}$.

\emph{Step 4.}  The second conjunct of step~1 is
$\Gamma \vebR \vebRC{c}{d}$.
\qed

\medskip
The form \isn{sgf\_hostG.sgv\_Lgen} states the same lemma with $\vdash$ and
with explicit premises that $c$, $d$, $c'$ and $e'$ are well-formed
terms of \rga; it follows from the form above by the definition of
$\vebR$.

\subsubsection{The line that differs: the principal step under a rule-implication}
\label{app:veb-line}

Let now a generic host be given at the empty bound list, with a
constant $\kc V$ of arity $1$ whose antecedent at the slot $d$ is
$\vebacc{d}$ (locale \isn{sgv\_exG}: the assumptions are
$\kc V \in E$, $\ar(\kc V) = 1$ and
$\ante(\kc V, d) = \vebacc{d}$).  The rows of the host that the
derivation uses are these; at the empty bound list rule (I) has no
bound premises.
\begin{center}
\small
\begin{tabular}{@{}lll@{}}
\toprule
name & rule & side conditions\\
\midrule
(hyp) & $c, \Gamma \vdash c$ & $c$ well-formed\\
(I) & from $\vebacc{d}, \Gamma \vdash b$ and $\Gamma \vdash d\NN$
   infer $\Gamma \vdash \ri{\kc V}{d}{b}$ & language guard\\
(E) & from $\Gamma \vdash \ri{\kc V}{d}{b}$ and
   $\Gamma \vdash \vebacc{d}$ infer $\Gamma \vdash b$ &
   language guard\\
\bottomrule
\end{tabular}
\end{center}
The motive of the induction is
\[
  \vebRCs{c} \;\equiv\; \forall e.\ \ri{\kc V}{e}{\vebRC{c}{e}}
  \qquad(\isn{sgv\_exG.sgv\_RCs}),
\]
a term of the extended language.  It is the formula $\vebRCall{c}$
with the disjunction $\neg\,\vebacc{e} \vee \cdot$ replaced by the
rule-implication at $\kc V$.

\begin{lem}[\isn{sgv\_lgen\_hyp.sgv\_RCall\_main\_H}, with
\isn{sgv\_exG.sgv\_lgen\_hyp\_holds}; exported as
\isn{sgv\_exG.sgv\_RCall\_main}]
\label{lem:veb-rcs}
\vp{classical; an admissible rule of every generic host with the
constant $\kc V$, at the empty bound list}
Let $\Gamma$ be well-formed in the extended language and $c$ a
well-formed term of \rga.  From $\Gamma \vdash c\NN$ and
$\Gamma \vdash \vebacc{c}$ infer $\Gamma \vdash \vebRCs{c}$.
\end{lem}

\paragraph{Proof.}
Apply the induction of \cref{lem:veb-ti}(1) along $\vebacc{c}$ at
the motive $\vebRCs{\cdot}$.  The motive is a term of the extended
language; this is the application of \iga's fixed-point rule at
\iga's accessibility body and a motive that contains a
rule-implication.  In the step, a context $\Delta$ that extends
$\Gamma$ and a well-formed term $z$ of \rga are given with
\[
  \Delta \vdash z\NN,
  \qquad
  \text{(IH)}\quad \Delta \vdash \forall y.\ \neg(y \ltv z) \vee \vebRCs{y} ,
\]
and the goal is $\Delta \vdash \vebRCs{z}$.  By the introduction of
a universal (\cref{lem:veb-ti}(4)) it suffices to derive
$\Delta_1 \vdash \ri{\kc V}{d}{\vebRC{z}{d}}$ for every $\Delta_1$
that extends $\Delta$ and every well-formed term $d$ of \rga with
$\Delta_1 \vdash d\NN$.  Let $D$ be the context
$\vebacc{d}, \Delta_1$.  It is well-formed in the extended language
and extends $\Delta_1$.
\begin{center}
\small
\begin{tabular}{@{}rp{0.36\textwidth}p{0.31\textwidth}l@{}}
\toprule
 & judgment & rule & from\\
\midrule
1 & $D \vdash \vebacc{d}$ & (hyp) & \\
2 & $D \vdash d\NN$ and $D \vdash z\NN$ & weakening &
    $\Delta_1 \vdash d\NN$, $\Delta \vdash z\NN$\\
3 & $D \vdash \vebRC{z}{d}$ & \cref{lem:veb-lgen} at $(z, d)$ and
    the context $D$ & 1, 2, and 3a to 3c\\
\midrule
\multicolumn{4}{@{}l}{\emph{The hypothesis (IH$_c$) of
  \cref{lem:veb-lgen}: for $\Theta$ that extends $D$, with
  $\Theta \vdash c'\NN$, $\Theta \vdash c' \ltv z$,
  $\Theta \vdash e'\NN$, $\Theta \vdash \vebacc{e'}$:}}\\
3a & $\Theta \vdash \vebRCs{c'}$ & instance of (IH) at $c'$,
    with $c' \ltv z$ (\isn{sgf\_hostG.sgv\_g\_IH}) & (IH)\\
3b & $\Theta \vdash \ri{\kc V}{e'}{\vebRC{c'}{e'}}$ & instance of
    the universal at $e'$ (\isn{gcalc\_sig\_beta.ir\_univE}) & 3a\\
3c & $\Theta \vdash \vebRC{c'}{e'}$ & (E) at the slot $e'$ &
    3b and $\Theta \vdash \vebacc{e'}$\\
\midrule
4 & $\Delta_1 \vdash \ri{\kc V}{d}{\vebRC{z}{d}}$ & (I) at the slot
    $d$ & 3 and $\Delta_1 \vdash d\NN$\\
\bottomrule
\end{tabular}
\end{center}
In line~3 the lemma is used in its form with $\vdash$
(\isn{sgf\_hostG.sgv\_Lgen}); the mechanization states that form as the one
assumption of a locale (\isn{sgv\_lgen\_hyp}, assumption
\isn{sgv\_lgen\_hyp.sgv\_Lgen\_A}) and discharges it by \cref{lem:veb-lgen}
(\isn{sgv\_exG.sgv\_lgen\_hyp\_holds}).  The context $D$ of line~3
and the contexts $\Theta$ of lines~3a to~3c contain the
rule-implications of (IH); this is why \cref{lem:veb-lgen} is
proved for contexts of the extended language.  In line~3a, (IH)
holds at $\Theta$ because $\Theta$ extends $\Delta$.  In line~4 the
context $D$ of line~3 is $\ante(\kc V, d), \Delta_1$, and rule (I)
discharges the antecedent; its slot premise is
$\Delta_1 \vdash d\NN$.  The language guard of lines~3c and~4 (the
rule-implication is well-formed in the extended language) holds
because $\kc V \in E$ and the slot and the consequent are well-formed
terms of \rga; the derived forms of rules (I) and (E) used here
(\isn{sri\_host0.sri\_ir\_I}, \isn{sri\_host.sri\_ir\_E}) obtain it
from the well-formedness of their premises.
\qed

\begin{lem}[\isn{sgv\_lgen\_hyp.sgv\_RC\_of\_acc\_H}; exported as
\isn{sgv\_exG.sgv\_RC\_of\_acc}]
\label{lem:veb-rc}
\vp{classical; an admissible rule of every generic host with the
constant $\kc V$, at the empty bound list}
Let $\Gamma$ be well-formed in the extended language, and $c$, $d$
well-formed terms of \rga.  From $\Gamma \vdash c\NN$,
$\Gamma \vdash d\NN$, $\Gamma \vdash \vebacc{c}$ and
$\Gamma \vdash \vebacc{d}$ infer $\Gamma \vdash \vebRC{c}{d}$.
\end{lem}

\paragraph{Proof.}
\begin{center}
\small
\begin{tabular}{@{}rlll@{}}
\toprule
 & judgment & rule & from\\
\midrule
1 & $\Gamma \vdash \vebRCs{c}$ & \cref{lem:veb-rcs} &
    $\Gamma \vdash c\NN$, $\Gamma \vdash \vebacc{c}$\\
2 & $\Gamma \vdash \ri{\kc V}{d}{\vebRC{c}{d}}$ & instance of the
    universal at $d$ & 1, $\Gamma \vdash d\NN$\\
3 & $\Gamma \vdash \vebRC{c}{d}$ & (E) at the slot $d$ &
    2, $\Gamma \vdash \vebacc{d}$\\
\bottomrule
\end{tabular}
\end{center}
\qed

\paragraph{The comparison with the bivalence rule.}
The imported lemma \isn{gcalc\_gfix.vk\_RCall\_main} derives
$\vebRCall{c}$ from $\vebacc{c}$ in a calculus with the bivalence
rule for $\Acc_{\ltv}$ at well-formed contexts $\Delta$:
\[
  \text{from } \vebacc{d}, \Delta \vdash X \text{ and }
  \Delta \vdash d\NN \text{ infer }
  \Delta \vdash \neg\,\vebacc{d} \vee X
  \qquad(\isn{gcalc\_accbiv.ir\_accbiv}).
\]
Its proof has the shape of the proof of \cref{lem:veb-rcs}.  The
induction is along $\vebacc{c}$ at the motive $\vebRCall{\cdot}$;
line~3 is the lemma \isn{gcalc\_gfix.vk\_Lgen}; lines~3b and~3c are an instance
of a universal and a disjunctive syllogism; and line~4 is the
bivalence rule at $X := \vebRC{z}{d}$.  The two proofs differ in
line~4 and in line~3c: rule (I) stands where the bivalence rule
stands, and rule (E) stands where the disjunctive syllogism stands.
Rule (I) and the bivalence rule have the same premises,
$\vebacc{d}, \Delta_1 \vdash \vebRC{z}{d}$ and
$\Delta_1 \vdash d\NN$.

\subsubsection{Part 1 of the theorem}
\label{app:veb-part1}

\begin{lem}[\isn{sgv\_exG.sgv\_WF\_gamma0}]
\label{lem:veb-wf}
\vp{derived, in every generic host with the constant $\kc V$, at
the empty bound list}
$\emptyset \vdash \WF(\ltv)$.
\end{lem}

\paragraph{Proof.}
By \cref{lem:veb-iface}(2) the restricted entailment $\vebR$ is a
calculus with \iga's fixed-point rule.  It is closed under the rule
(RCacc): at a well-formed context $\Gamma$ of \rga, the premises of
(RCacc) at $\vebR$ give the premises of \cref{lem:veb-rc}, the
terms $c$ and $d$ are well-formed terms of \rga because
$c\NN$ and $d\NN$ are, and the conclusion $\vebRC{c}{d}$ is a
well-formed term of \rga.  \Cref{lem:veb-factor} at $\vebR$ gives
$\emptyset \vebR \WF(\ltv)$, hence $\emptyset \vdash \WF(\ltv)$.
\qed

\medskip
\noindent\textbf{\Cref{thm:veblen}, part~1} (\isn{rga.sgv\_T1\_WF};
first conjunct of \isn{rga.sgv\_separation}).
\vp{derived, in the host at $\Tv$}
\emph{The host at $\Tv$, with the full fixed-point rule and the
empty bound list, derives $\emptyset \hst{\Tv} \WF(\ltv)$.}

\paragraph{Proof.}
The data of $\Tv$ are: the numeral package; one constant with the
code $10$, of arity $1$ and rank $0$; and the antecedent
$\ante(\kc V, \vec t\,) = \vebacc{t_1}$ (\isn{rga.sgv\_ante\_def}).
\vp{classical} These data form a table (\isn{rga.sgv\_tab}, the table part of
\isn{rga.sgv\_tab\_lv}): the code $10$ is at least $10$, the
antecedent commutes with substitution, it is well-formed in the
extended language when the slot is, and it mentions only constants of
rank below the rank of $\kc V$ when the slot does.  With the order of
the numeral package, these are the premises of the criterion for
tables without self-mention (\isn{rga.sri\_tab\_lvI}), which the
development proves through the scan criterion.  The host with the full fixed-point rule at
this table and the empty bound list is generic by
\cref{lem:veb-iface}(4), and it has the constant $\kc V$
(\isn{rga.sgv\_T1}).  \Cref{lem:veb-wf} applies.
\qed

\medskip
The restricted host at $\Tv$ is also generic: its fixed-point rule
at a body of the restricted grammar is the closure condition of
\S\ref{app:veb-iface}, because the restricted grammar is \iga's
grammar (\S\ref{app:dec-conv}).  So \cref{lem:veb-wf} applies to it
as well (\isn{rga.sdt\_T1R\_WF}); \cref{cor:notdecided} uses this.

\subsubsection{Part 2 and the separation}
\label{app:veb-part2}

\medskip
\noindent\textbf{\Cref{thm:veblen}, part~2}
(\isn{gi.gi\_not\_WF\_gamma0}; second conjunct of
\isn{rga.sgv\_separation}).
\vp{classical}
\emph{\iga does not derive $\WF(\ltv)$ from no hypothesis.}

\medskip
This is a theorem of the \iga development (theory
\isn{IGA\_StageOrd}).  The development of this paper cites it and
does not re-prove it; its proof is not transcribed.  The following
facts of that development are the ones through which the cited
proof runs, as far as its proof text names them.
\begin{itemize}
\item \isn{gi.gi\_not\_WF\_gamma0} is an instance of
  \isn{gi.gi\_not\_WF\_above\_pw}: for a closed domain term $D$ and
  a valid notation $x$ at or above the notation $\varphi(\omega,0)$
  (\isn{rga.veb\_pw}) whose code satisfies $D$ in the omega-model, \iga
  does not derive the well-foundedness sentence of $\ltv$ over $D$
  from no hypothesis.  The instance takes $D$ to be the domain of
  all numbers and $x$ to be $\varphi(\omega,0)$ itself
  (\isn{rga.veb\_pw\_valid}).
\item The proof of \isn{gi.gi\_not\_WF\_above\_pw} uses the
  stage-indexed soundness theorem of \iga below this notation
  (\isn{gi.gi\_stage\_sound\_below\_pw}): a derivation from no
  hypothesis is true at a stage below $\varphi(\omega,0)$.  It then
  reads the well-foundedness sentence at that stage, at the code of
  $x$ (\isn{rga.omvS\_all\_inst}, \isn{rga.omvS\_guard\_or}), and uses that
  an accessibility atom true at a stage holds only of notations
  below a bound given by the stage (\isn{rga.acc\_stage\_ge}).  This
  places $x$ below $\varphi(\omega,0)$, against the hypothesis on
  $x$ and the irreflexivity of the order (\isn{veb\_irr}, a top-level fact).
\end{itemize}
The cited proof does not use the biconditional
\isn{gi.gi\_acc\_iff\_below\_pw} that the body quotes after the
theorem.  The biconditional and part~2 are both consequences of the
stage-indexed soundness theorem; the body's sentence describes the
\iga paper's result and is correct as a description, and the
dependency of part~2 is the one stated here.

\medskip
\noindent\textbf{The separation} (\isn{rga.sgv\_separation},
\isn{rga.sgv\_tables\_separation}).
\vp{classical}
\emph{(a) $\emptyset \hst{\Tv} \WF(\ltv)$.  (b) \iga does not
derive $\WF(\ltv)$ from no hypothesis.  (c) Every judgment of \iga,
at every context, is a judgment of the host at $\Tv$.  The same
three statements hold with ``the host with the full fixed-point
rule at the empty table and the empty bound list, for any arity and
antecedent functions'' in place of ``\iga''.}

\paragraph{Proof.}
(a) is part~1, (b) is part~2, and (c) is
\cref{lem:veb-iface}(4) at $\Tv$.  For the second form, the step
relation of the host at the empty table is \iga's step relation
(\isn{rga.sgv\_empty\_step}, the fact behind the first part of
\cref{thm:empty}; \S\ref{app:s4-empty}),
and the statement is rewritten along this equation.
\qed

\subsubsection{The converse reading: bivalence in the host}
\label{app:veb-giv}

The last paragraph of \S\ref{sec:veblen} says that every judgment
of \iga extended by the bivalence rule for $\Acc_{\ltv}$ is a
judgment of the host at $\Tv$.

\begin{lem}[\isn{sgv\_exG.sgv\_giv\_incl}]
\label{lem:veb-giv}
\vp{classical}
At every generic host with the constant $\kc V$ at the empty bound
list, every judgment of \iga extended by the bivalence rule for
$\Acc_{\ltv}$ (\isn{giv\_calc.givR} at \isn{rga.vOp}) is a judgment of
the host.
\end{lem}

\paragraph{Proof.}
The restricted entailment $\vebR$ is a calculus with \iga's
fixed-point rule (\cref{lem:veb-iface}(2)) that derives
$\WF(\ltv)$ (\cref{lem:veb-wf}).  The imported theorem
\isn{gcalc\_gfix.g\_accbiv\_of\_WF\_gamma0} says that such a
calculus is closed under the bivalence rule for $\Acc_{\ltv}$
(\isn{sgv\_exG.sgv\_accbiv\_R}).  The extended system's step
relation is \iga's step relation or a step of the bivalence rule,
and the imported embedding theorem for a calculus that is closed
under each step of a step relation (\isn{gcalc\_sig.g\_embed}; the
step of \iga by \isn{gcalc\_gfix.gi\_step}) gives the inclusion into $\vebR$, hence into
$\vdash$.  Neither imported proof is transcribed.
\qed

\subsubsection{What is not shown}

\begin{itemize}
\item The proofs of the imported facts: the facts about codes of
  \S\ref{app:veb-kit}, the two embedding theorems, the closure of a
  calculus that derives $\WF(\ltv)$ under the bivalence rule, and
  part~2 with everything it rests on (the stage-indexed soundness
  theorem of the \iga development).  Part~2 is classical and uses
  the omega-model of \iga; no derivation in a system corresponds to
  it.
\item Variants of \cref{lem:veb-lgen,lem:veb-rc} with fewer
  hypotheses.  The mechanization states the lemmas with the
  hypotheses given here.  The one related fact is that \iga itself
  is not closed under (RCacc) at well-formed contexts.
\item A converse of \cref{lem:veb-giv} for the host with the full
  fixed-point rule.  \Cref{thm:eqgiv} states the converse for the
  restricted host, at well-formed contexts and conclusions of \rga
  (\S\ref{app:dec-eqgiv}).
\item Anything at a bound list other than the empty one.  The
  locale \isn{sgv\_exG} fixes the empty bound list, and
  \cref{lem:veb-rcs,lem:veb-rc,lem:veb-wf,lem:veb-giv} are stated
  there.  \Cref{lem:veb-iface,lem:veb-ti,lem:veb-lgen} hold at
  every bound list.
\item A second, classical proof that the Veblen order is
  well-founded, read off from the soundness of the host at $\Tv$
  (\isn{rga.sgv\_T1\_wf\_vOp}), is in the development and is not
  part of \cref{thm:veblen}.
\end{itemize}

\providecommand{\fournr}[1]{\mathrm{nr}(#1)}            %
\providecommand{\fourtr}[1]{\mathrm{tr}(#1)}            %
\providecommand{\fourst}[2]{\models^{#1} #2}            %

\subsection{The four further notation orders}
\label{app:four-top}

This section treats \cref{thm:four}.
This section is a \emph{proof sketch} in the sense of the head of this
appendix: it restates each result with its hypotheses and its
Isabelle name, names the key lemma, and gives the structure of the
mechanized proof with each step tied to a named fact; it transcribes
no case of an induction.  The checked proof of each result is the
Isabelle fact named at the result.  The proof of \cref{thm:veblen}
(\S\ref{app:veb}) is the proof given in full that the four parts
resemble, and the section says, part by part, how a part differs
from that proof.  Seven names of this section are declared at the
top level and carry no qualifier: \isn{sgs\_emb}, \isn{sgs\_h},
\isn{sgs\_unrd}, \isn{sgs\_rd\_unrd}, \isn{ot\_rd\_iso},
\isn{otq\_emb} and \isn{otq\_wf\_cnt}.

\subsubsection{The statement, and its three conjuncts}
\label{app:four-stmt}

Each part of \cref{thm:four} is one theorem of HOL, a conjunction of
three statements about a host $\hst{T}$ and a sentence $\varphi$:
\begin{enumerate}
\item[(a)] \vp{derived, in the host at $T$}$\emptyset \hst{T} \varphi$;
\item[(b)] \vp{classical}$\emptyset \nigad \varphi$;
\item[(c)] \vp{classical}every judgment of \iga is a judgment of the
  host at $T$.
\end{enumerate}
The mechanization proves the three conjuncts independently and joins
them by propositional reasoning.  Every host of this section is the
host of the main text: the fixed-point rule with the grammar of
\S\ref{sec:gfix}, and the empty bound list.  The orders $\ltbh$,
$\ltk k$ and $\ltw$ are the comparison terms of the \emph{countable
parts} of the notation systems (\isn{rga.bOpC}, \isn{rga.oOpCK}~$k$,
\isn{rga.oOpC}), as \cref{tab:four} says, and $\ltq$ is the
comparison term \isn{rga.sgq\_R}.
\begin{center}
\small
\begin{tabular}{@{}lllll@{}}
\toprule
part & sentence $\varphi$ & the conjunction & conjunct (a) & conjunct (b)\\
\midrule
1 & $\WF(\ltbh)$ & \isn{rga.sgs\_separation\_bh}
  & \isn{rga.sgb\_T\_WF} & \isn{gi.sgs\_not\_WF\_bOpC}\\
2 & $\WF(\ltk k)$, $k \ge 1$ & \isn{rga.sgs\_separation\_otk}
  & \isn{rga.sgu\_WF\_otk} & \isn{gi.sgs\_not\_WF\_oOpCK}\\
3 & $\WF(\ltw)$ & \isn{rga.sgs\_separation\_omega}
  & \isn{rga.sgl\_WF\_omega\_tab} & \isn{gi.sgs\_not\_WF\_oOpC}\\
4 & $\WF(\ltq)$ & \isn{rga.sgs\_separation\_q}
  & \isn{rga.sgcw\_WF\_q} & \isn{gi.sgs\_not\_WF\_sgq}\\
4 & $\forall x.\,\Acc_{\ltq}(x)$ & \isn{rga.sgs\_separation\_acc\_q}
  & \isn{rga.sgq\_acc\_all} & \isn{gi.sgs\_not\_acc\_sgq}\\
\bottomrule
\end{tabular}
\end{center}
Part~4 is two theorems, one for each of its two sentences.  In part~2
the hypothesis $k \ge 1$ is a hypothesis of the HOL theorem, and the
theorem is about the one table $\Tu$ for every such $k$.  Conjunct (c)
is, in all five rows, the inclusion of \cref{thm:empty}
(\isn{sgf\_hostG.sgv\_iga\_incl}) at the host of the row; the proof of
that theorem is in \S\ref{app:s4-empty}.  \S\ref{app:four-neg} treats
conjunct (b) for all parts at once, and \S\ref{app:four-pos} treats
conjunct (a) part by part.

\subsubsection{The parts about \iga: one method}
\label{app:four-neg}

\paragraph{Two relations of a comparison term.}
Let $R$ be a closed term of \rga.  The \iga development reads $R$ in
the least omega-model in two ways.  The \emph{true relation}
$\fourtr R$ (\isn{rga.accRelO}) is the set of pairs $(y, x)$ of
numbers such that $R \cdot \bar y \cdot \bar x$ is true in that model.
The \emph{not-refuted relation} $\fournr R$ (\isn{rga.accRelN}) is the
set of pairs $(y, x)$ such that $R \cdot \bar y \cdot \bar x$ is not
false in that model.  A pair of the true relation is a pair of the
not-refuted relation.  The sentence $\WF(D, R)$ (\isn{rga.trmWF}) is
$\forall x.\ \neg D(x) \vee \Acc_R(x)$ for a closed term $D$, the
\emph{domain}; the sentence $\WF(R)$ of the main text is $\WF(D, R)$
at the domain of all numbers (\isn{rga.trmNatD}).

\paragraph{Stages.}
The \iga paper refines the omega-model by \emph{stages}.  A stage is a
valid term of the Veblen notation, the stages are compared by the
comparison $<$ of the notation, and $\fourst{\beta}{c}$ says that the
closed sentence $c$ is true at the stage $\beta$
(\isn{rga.omvS}).  The term $\varphi(\omega, 0)$ of the notation is
the bound that the main text names after \cref{thm:veblen}
(\isn{rga.veb\_pw}).  Three facts about stages are imported from the
\iga development and one from the development of the ordinal-notation
sessions; their proofs are not transcribed.
\begin{itemize}
\item \emph{Stage-indexed soundness} (\isn{gi.gi\_stage\_sound\_below\_pw}).
  \vp{classical} If $\emptyset \igad c$, then there are a number $n$
  and a stage $S$ with $\fourst{S}{c}$ and
  $S < \varphi(n+1, 0) < \varphi(\omega, 0)$.
\item \emph{Instances} (\isn{rga.omvS\_all\_inst}).  \vp{classical} If
  $\fourst{\beta}{\forall x.\,b(x)}$, then for every number $y$ there
  is a stage $\beta' < \beta$ with $\fourst{\beta'}{b(\bar y)}$.
\item \emph{Guards} (\isn{rga.omvS\_guard\_or}).  \vp{classical} If
  $\fourst{\beta}{\neg g \vee b}$ and $g$ is true in the least
  omega-model, then there is a stage $\beta' < \beta$ with
  $\fourst{\beta'}{b}$.
\item \emph{The rank lemma} (\isn{rga.acc\_stage\_ge\_gen}).
  \vp{classical} Let $R$ be closed, let $B$ be a term of the notation,
  and let $g$ be a map from the terms of the notation to the numbers
  such that $(g(s), g(x)) \in \fournr R$ for all valid terms $s < x <
  B$.  If $x$ is valid, $x < B$, and
  $\fourst{\beta}{\Acc_R(\overline{g(x)})}$, then $x \le \beta$.
\end{itemize}
The rank lemma says that an accessibility atom at the image of $x$
is true only at stages from $x$ on.

\begin{lem}[The tool; \isn{gi.gi\_not\_WF\_of\_emb}]
\label{app:four-lem-tool}
\vp{classical}
Let $D$ and $R$ be closed terms of \rga such that $D \cdot \bar m$ is
true in the least omega-model for every number $m$.  Let $g$ be a map,
defined in HOL, from the terms of the Veblen notation to the numbers
such that
\[
  (g(s), g(x)) \in \fournr R
  \quad\text{for all valid terms $s < x < \varphi(\omega, 0)$.}
\]
Then $\emptyset \nigad \WF(D, R)$.
\end{lem}

\pfsketch
Suppose $\emptyset \igad \WF(D, R)$.
\begin{enumerate}
\item Stage-indexed soundness gives a number $n$ and a stage $S$ with
  $\fourst{S}{\WF(D, R)}$ and $S < P < \varphi(\omega, 0)$, where
  $P = \varphi(n+1, 0)$.
\item The fact about instances, at the number $g(P)$, gives a stage
  $\beta < S$ at which $\neg D(\overline{g(P)}) \vee
  \Acc_R(\overline{g(P)})$ is true.  The domain $D$ is true at every
  numeral, so the fact about guards gives a stage $\beta' < \beta$
  with $\fourst{\beta'}{\Acc_R(\overline{g(P)})}$.
\item The rank lemma, at $B = \varphi(\omega, 0)$ and $x = P$, gives
  $P \le \beta'$.
\item So $P \le \beta' < \beta < S < P$, which contradicts the
  irreflexivity of the comparison on valid terms.
\end{enumerate}
The \iga paper's theorem for the Veblen order itself, which is part~2
of \cref{thm:veblen} (\isn{gi.gi\_not\_WF\_gamma0}), has the same
structure, instantiated at the notation $\varphi(\omega,0)$ itself
instead of at $P$, with the rank lemma for the notation order
(\isn{rga.acc\_stage\_ge}), which has no bound hypothesis, in the
place of the general one.  The general lemma takes $P$ below the
bound because the map $g$ is given only below $\varphi(\omega,0)$.
The proof does not use the characterization quoted after
\cref{thm:veblen} (\isn{gi.gi\_acc\_iff\_below\_pw}) in either
direction: it uses the stage-indexed soundness theorem directly, and
from the rank lemma only that an accessibility atom true at a stage
bounds the notation below that stage.  No property of a host enters.

\paragraph{The maps.}
The four instances use one embedding of the Veblen notations below
the bound into the terms of Buchholz's notation as the \iga
development formalizes them (the type of terms with levels in the
numbers, called OT terms below), composed with a coding that depends
on the order.

\begin{lem}[The embedding; \isn{sgs\_emb}]
\label{app:four-lem-emb}
\vp{classical}
There is a map $h$ from the terms of the Veblen notation to the OT
terms (\isn{sgs\_h}) such that, for valid terms
$s < x < \varphi(\omega, 0)$, the terms $h(s)$ and $h(x)$ are valid,
countable and of level at most $1$, and $h(s)$ lies below $h(x)$ in
the comparison of the OT terms.
\end{lem}

\noindent
The lemma is pure HOL; its proof is not described here.  The maps $g$ of
\cref{app:four-lem-tool} are then the following.
\begin{center}
\small
\begin{tabular}{@{}llll@{}}
\toprule
part & order & the map $g$ & the hypothesis of the tool\\
\midrule
3 & $\ltw$ & the code of $h(x)$ as an OT term
  & \isn{rga.sgs\_rel\_oOpC}\\
2 & $\ltk k$, $k \ge 1$ & the same code
  & \isn{rga.sgs\_rel\_oOpCK}\\
1 & $\ltbh$ & the code, as a term of the level-$1$ system, of the
  preimage of $h(x)$ & \isn{rga.sgs\_rel\_bOpC}\\
4 & $\ltq$ & the code of the image of $h(x)$ in the own-terms system
  & \isn{rga.sgs\_rel\_sgq}\\
\bottomrule
\end{tabular}
\end{center}
For parts~2 and~3 the hypothesis follows from \cref{app:four-lem-emb}
because the not-refuted relation and the true relation of $\ltw$ and
of $\ltk k$ coincide and are the comparison of valid countable OT
terms on codes (with the level bound $k$ for $\ltk k$; a term of
level at most $1$ has level at most $k$ when $k \ge 1$).  For part~1
the terms of the level-$1$ system are read into the OT terms by a map
that is an order isomorphism onto the valid OT terms of level at most
$1$ (the properties of the map are packaged in \isn{ot\_rd\_iso}); the preimage in the table is the inverse
reading (\isn{sgs\_unrd}, with \isn{sgs\_rd\_unrd}), and the
not-refuted relation of $\ltbh$ on codes of such terms is the
comparison of valid countable terms.  For part~4 the map composes $h$
with the embedding of the OT terms into the own-terms system, where a
level $n$ becomes the term that names $n$ (\isn{otq\_emb}), and with
the coding of that system; the hypothesis holds because the composed
map preserves the reading of the package's comparison and a pair at
which the comparison of a package holds is not refuted
(\isn{rga.sgsq\_accRelN\_pk}).  In all four cases the domain is the
domain of all numbers, which is true at every numeral.

The hypothesis of the tool is membership in the not-refuted relation.
The proof idea in the main text says that the map goes ``into the
true relation of the order's comparison term''; that is a sufficient
condition, and it is what the instances establish for parts~1 to~3.

\paragraph{The accessibility form at $\ltq$.}
The second sentence of part~4 is reduced to the first.

\begin{lem}[\isn{rga.sgcw\_WF\_of\_acc}]
\label{app:four-lem-wfacc}
\vp{classical; an admissible rule of \rga}
Let $R$ be a closed well-formed term of \rga and $\Gamma$ a
well-formed context.  If $\Gamma \rgad \forall x.\,\Acc_R(x)$, then
$\Gamma \rgad \WF(R)$.
\end{lem}

\noindent
The derivation behind the lemma instantiates the hypothesis at a
fresh number and introduces the disjunction
$\neg D(x) \vee \Acc_R(x)$ on its right.  The accessibility term of
the hosts (\isn{rga.sri\_acc}) and \iga's atom are the same term
(\isn{rga.sri\_acc\_eq}).  Now suppose
$\emptyset \igad \forall x.\,\Acc_{\ltq}(x)$.  Every derivation of
\rga is a derivation of \iga (\isn{gi.entails\_embed}), so the lemma,
with the sentence as its one hypothesis, and a cut give
$\emptyset \igad \WF(\ltq)$, contrary to
\isn{gi.sgs\_not\_WF\_sgq}.  This is \isn{gi.sgs\_not\_acc\_sgq}.

\subsubsection{The derivations, part by part}
\label{app:four-pos}

The four derivations are long, and the paper does not print them.
The descriptions below say, for each part, at which generality the
derivation is mechanized, which derivation of the \iga development it
follows where there is one, and what the table supplies.  The descriptions give the structure of each derivation only.

\paragraph{Part~1: $\WF(\ltbh)$ at $\Tbh$.}
\vp{derived, in the host at a table with the two constants}
The derivation is stated for every table that has a constant $\kc A$
of arity $1$ with $\ante(\kc A, d) = \Acc_{\ltbh}(d)$ and a constant
$\kc R$ of arity $2$ with $\ante(\kc R, x, j) = R_1(j, x)$, at the
empty bound list (the locale \isn{sgb\_ex}; the theorem is
\isn{sgb\_ex.sgb\_WF\_bh}).  $\Tbh$ is the table with exactly these
two constants, both of rank $0$, over the numeral package, and
\isn{rga.sgb\_T\_WF} is the instance.  The derivation follows the
\iga development's derivation of the same sentence from the bivalence
rule for the accessibility atom of $\ltbh$, with two replacements.
\begin{enumerate}
\item The \iga derivation uses a second accessible part, that of the
  restricted order $R_1$, and decides $R_1$ by one case split in order
  to use the body of that accessible part.  The host's derivation uses
  $\Wri{\kc R}(x) \equiv \forall j.\ \ri{\kc R}{x,j}{\Wri{\kc R}(j)}$
  in its place.  The introduction of $\Wri{\kc R}$ puts the comparison
  $R_1(j, x)$ into the context by rule (I)
  (\isn{sgb\_ex.sgb\_I}), and the case split disappears.
\item Where the \iga derivation introduces a guard ``if $d$ is
  accessible'' by the bivalence rule and later discharges the guard by
  disjunctive syllogism, the host's derivation uses rule (I) and rule
  (E) at the constant $\kc A$ (\isn{sgb\_ex.sgb\_RIA\_I},
  \isn{sgb\_ex.sgb\_RIA\_E}).
\end{enumerate}
The second replacement is the replacement of the proof of
\cref{thm:veblen}, with $\kc A$ in the place of $\kc V$; the first
replacement has no counterpart there, since the Veblen derivation has
no second accessible part.  The headline steps are a lemma that puts
every canonical valid code into the guard set
(\isn{sgb\_ex.sgb\_m\_all}), by an induction on the fields of a code
with a motive of \rga, from lemmas proved by field inductions whose
motives are rule-implications at $\kc A$, and the passage from that lemma
to accessibility of every code by the collapsing function of the
notation.

\paragraph{The level-$1$ sentences at $\Tbh$ (\cref{prop:bh1}).}
\phantomsection\label{app:four-bh1}%
\vp{derived, in the host at a table with the two constants}
The proposition is stated in the locale of part~1
(\isn{sgb\_ex.sgbb\_WF\_ot1}, \isn{sgb\_ex.sgb\_B87\_lit1}), and
\isn{rga.sgb\_T\_WF\_ot1} and \isn{rga.sgb\_T\_B87\_lit1} are the
instances at $\Tbh$.  The sentence of its part~1 is the
well-foundedness sentence of the comparison term $\ltk 1$
(\isn{rga.oOpCK}~$1$), the sentence of row~2 of the table of
\S\ref{app:four-stmt} at $k = 1$; the sentence of its part~2 is
\isn{rga.sgcLit}~$1$, the sentence of \isn{rga.sgc\_B87\_lit\_univ}
at $k = 1$.  The proof has three steps.  Only the first uses the rules
of rule-implication; the second is a derivation in \rga, and the
third uses only rules that the host shares with \iga.
\begin{enumerate}
\item \emph{The sentence $\WF(\ltbh)$}: part~1 above
  (\isn{sgb\_ex.sgb\_WF\_bh}).
\item \emph{The two codings compared at canonical forms.}
  \vp{derived, in \rga}  Let $c$ be the closed term of \rga that
  computes the canonical form of a code in the coding behind
  $\ltk k$; it is total.  The body of $\ltk 1$ at $y, x$
  (\isn{rga.oOCKB\_def}) is the conjunction of the comparison of the
  two codes, their countability and validity, and the two tests that
  no label of $y$ or of $x$ exceeds~$1$.  \rga derives, for numbers
  $y$ and $x$, that this body implies the body of $\ltbh$ at
  $c(y), c(x)$ (\isn{rga.sgbb\_transport}).  The three ingredients
  are: the comparison (\isn{rga.sgbb\_lt}: if the comparison of the
  first coding puts $y$ below $x$ and both have labels at most~$1$,
  then the comparison of the level-$1$ system puts $c(y)$ below
  $c(x)$; by an induction on the pair of codes), countability
  (\isn{rga.sgbb\_cnt}), and validity (\isn{rga.sgbb\_val}, by an
  induction on the code, with the agreement of the two tests for the
  side condition on collapsing terms, \isn{rga.sgbb\_gb}).  All
  motives are decided, and no rule of a host and no ground induction
  is used.  These are derivations inside \rga; the bridge theorem
  \isn{rga.oOp\_bh\_bridge} of \S\ref{app:cmp-bridge} is a
  statement of HOL about the true pairs of the two order terms, and
  it is not used here.
\item \emph{Well-foundedness along an inverse image}
  (\isn{gcalc\_gfix.sgbb\_g\_WF\_img}).
  \vp{an admissible rule of every calculus with \iga's fixed-point
  rule}  Let $R$ and $R'$ be closed comparison terms, $R'$ decided at
  numbers, and $F$ a closed term that is total on the numbers, and
  let the calculus derive $R(F \cdot y, F \cdot x)$ from
  $R'(y, x)$ for numbers $y$ and $x$.  Then from $\WF(R)$ the
  calculus derives $\WF(R')$.  The proof is transfinite induction
  along $R$ (\iga's rule, from $\WF(R)$) at the motive
  ``for all $u$, if $F \cdot u = z$ then $u$ is accessible in $R'$'':
  a number $u$ with $F \cdot u = z$ is accessible in $R'$ by the
  closure of accessibility, since each $w$ with $R'(w, u)$ has
  $R(F \cdot w, z)$ and the induction hypothesis at $F \cdot w$
  applies to $w$.  The motive at $z = F \cdot u$ gives the
  accessibility of every $u$.  No rule-implication occurs; the host
  has the rule because it is such a calculus (\cref{lem:tr-entR} at
  the table).
\end{enumerate}
Steps~1 to~3 at $R = \ltbh$, $R' = \ltk 1$ and $F = c$ give part~1.
Part~2 is the rule of the table of \S\ref{app:cmp-term} at $k = 1$, from
$\emptyset \vdash \WF(\ltk 1)$ to the termination sentence
(\isn{sgf\_host.sgc\_B87\_lit\_T}), applied to part~1.  The
proposition states nothing about \iga, and it is not one of the
conjunctions of \S\ref{app:four-stmt}.

\paragraph{Part~2: $\WF(\ltk k)$ at $\Tu$.}
\vp{derived, in the host at a table with $2k$ constants}
For a fixed $k \ge 1$ the derivation is stated for every table that
has, for each $i < k$, a constant $\kc R_i$ of arity $2$ and a
constant $\kc M_i$ of arity $1$ whose antecedents are the ones the
main text describes: the antecedent of $\kc M_i$ at $y$ is the
$i$-th guard $M_i(y)$, written with the constants
$\kc R_0, \ldots, \kc R_{i-1}$, and the antecedent of $\kc R_i$ at
$x, j$ is the conjunction of $M_i(j)$ and the comparison of $j$ with
$x$ in the order of level $k$ (the locale \isn{sgo\_ex}, at the
empty bound list; the theorem is \isn{sgo\_ex.sgo\_WF\_otk}).  The
derivation follows the \iga development's derivation of the same
sentence from $k$ bivalence rules, one per restricted order.  The
replacement is that of part~1, once per level: the $i$-th restricted
order is $\Wri{\kc R_i}$, and the motive of the induction on the
fields of a code, which carries a negated guard in the \iga
derivation, is a rule-implication at $\kc M_i$
(\isn{sgo\_ex.sgo\_MG\_I}, \isn{sgo\_ex.sgo\_MG\_E}).  The inductions
on the level index $i$ are inductions in HOL, as in the source: the
theorem gives one derivation for each $k$.

At the universal table every code from $1000$ on is a constant, and a
code determines a template (\S\ref{sec:table}).  The mechanization
defines two families of codes by recursion on the level
(\isn{rga.sgu\_kRo}, \isn{rga.sgu\_kMo}), proves that their templates
are good and that their antecedents are the antecedents above, and so
obtains, for every $k \ge 1$, that $\Tu$ with these codes is a table
of the locale (\isn{rga.sgu\_ot\_ex}).  \isn{rga.sgu\_WF\_otk} is the
instance.

\paragraph{Part~3: $\WF(\ltw)$ at $\Tl$.}
\vp{derived, in the host at $\Tl$}
The \iga development has no derivation from rules to follow.  The
table $\Tl$ has four constants over the numeral package: $\kc K$
(arity $3$, rank $0$, with the slots level, point and predecessor),
whose antecedent mentions $\kc K$ itself under a guard literal, and
three constants of rank $1$ that mention $\kc K$ only and carry
motives.  \vp{classical} These data form a table
(\isn{rga.sgl\_tab}): the antecedent of $\kc K$ meets the guard
condition through the clause for a constant of the same rank with a
level slot (\isn{rga.gd\_sp}), and the three other antecedents mention
only the constant $\kc K$, of rank below their own, which gives the
guard condition for them (\cref{lem:app-gd}(5)).  \vp{classical} No rank function makes the data
a table without self-mention (\isn{rga.sgl\_not\_old}).

With $W(u, x)$ the accessible part, in rule-implication form over
$\kc K$, of the restricted order at the level $u$
(\isn{rga.sgl\_W}), the derivation has six stages, named here as the
theory names them: the low codes, by an induction on codes whose
motive $\ri{\kc{KL}}{u,y}{W(u,y)}$ is a rule-implication at one of
the constants of rank $1$; the level constants at a \emph{variable}
level $n$; a lemma that passes from membership in $W(u, \cdot)$ below
the head level $u$ to the set whose progressiveness the next stage
uses; the collapse terms; every valid countable code is in
$W(0, \cdot)$; and accessibility in $\ltw$ with the sentence
$\WF(\ltw)$ (\isn{rga.sgl\_WF\_omega\_tab}).  The second stage is
stated at a level term $n$ that the context derives to be a number,
possibly a variable, so that its result can be used under a
quantifier over the level.
The difference from the proof of \cref{thm:veblen} is that the
derivation is not a transcription of a derivation from a bivalence
rule: the quantification over the level inside one sentence of the
host is available because one constant with a level slot stands for
the whole family of restricted orders.

\paragraph{Part~4: accessibility and $\WF(\ltq)$ at $\Tq$.}
\vp{derived, in the host at $\Tq$}
$\Tq$ has the constants of $\Tl$ over the own-terms package, and the
antecedent of $\kc K$ at the level $u$ begins with the conjunct
$\Acc_{\ltq}(u)$.  \vp{classical} These data form a table
(\isn{rga.sgq\_tab}): $\kc K$ meets the accessibility condition by
its second alternative, the conjunct, and the three other constants
by its third alternative, the scan by rank; the own-terms package is a valued order package
(\isn{rga.sgq\_ordv}).  No fact about the well-foundedness of the
order is used for the table condition.

The host derives $\forall b.\,\Acc_{\ltq}(b)$
(\isn{rga.sgq\_acc\_all}).  The derivation reuses the derived rules
of part~3 for a constant with a level slot (the locale \isn{sgl\_k},
instantiated by \isn{rga.sgq\_k\_inst}).  A level is a countable term
of the system itself, and a level is usable in the derivation once the
host has derived the accessibility of the level.  The conjunct
$\Acc_{\ltq}(u)$ of the antecedent is supplied inside the derivation,
by an induction along the accessibility of the level and an outer
course-of-values induction on codes.  The sentence
$\WF(\ltq)$ then follows by \cref{app:four-lem-wfacc}, carried into
the host by the inclusion of \rga's derivations and a cut
(\isn{sgf\_host.sgcw\_WF\_T}; the instance is \isn{rga.sgcw\_WF\_q}).
So at the host, as on the side of \iga, the well-foundedness sentence
and the accessibility sentence are linked by the same admissible
rule, in opposite roles: the host derives accessibility first and
$\WF(\ltq)$ from it, and the non-derivability of accessibility in
\iga is obtained from the non-derivability of $\WF(\ltq)$.

\vp{classical} Two facts of HOL about the order accompany part~4.
The reading of the package's comparison is a well-founded relation on
the numbers (\isn{rga.sgq\_wf}), by the soundness of the host at
$\Tq$ applied to the derived accessibility sentence; and the
comparison of the own-terms system restricted to its valid countable
terms is well-founded by a proof that uses no host
(\isn{otq\_wf\_cnt}).  The first fact is about a relation on numbers
and the second about the relation on terms that the first one codes.

\subsubsection{Which derived rules the derivations use}
\label{app:four-kits}

The main text ends \S\ref{sec:worked} with the sentence that the
derivations of \S\ref{sec:four} use the pattern of \cref{prop:kit}.
The sentence is about the pattern.  The four rules of
\cref{prop:kit} as mechanized (\isn{sgf\_ex.sgr\_acc\_ind} and its
three companions) are used by the worked example of
\S\ref{sec:worked} only.  Each derivation of this section has its own
derived rules of the same two shapes, mechanized separately, and each
rule~1 is closed by the host's fixed-point rule
\isn{sgf\_host.sgf\_ir\_gfix}: at $\Tbh$ and at the tables for
$\ltk k$ by the same instance as rule~1 of \cref{prop:kit}
(\isn{sgf\_ex.sgf\_acc\_ir\_gfix} at the body of $\Wri{\kc k}$), and
at $\Tl$ and $\Tq$ at the body of $W(u,\cdot)$
(\isn{rga.sgl\_Phi}), which carries the level guard.  All the rules below are admissible rules of
the host, and so statements of HOL.
\begin{center}
\small
\begin{tabular}{@{}>{\raggedright\arraybackslash}p{0.2\linewidth}>{\raggedright\arraybackslash}p{0.36\linewidth}>{\raggedright\arraybackslash}p{0.36\linewidth}@{}}
\toprule
table & rule~1 (induction along $W$) & rule~2 (elimination at a predecessor)\\
\midrule
$\Tbh$, constant $\kc R$ & \isn{sgb\_ex.sgb\_TI}
  & \isn{sgb\_ex.sgb\_IH}; the antecedent is $R_1(j, z)$\\
tables for $\ltk k$, a constant $\kc c$ of arity $2$
  & \isn{sgf\_host0.sgo\_cTI}
  & \isn{sgf\_host0.sgo\_cIH}; the antecedent is $\ante(\kc c, z, j)$,
    not specified further\\
$\Tl$ and $\Tq$, the constant $\kc K$ with a level slot
  & \isn{sgl\_k.sgl\_WTI}, at a level $u$ that the context derives to
    be a number
  & \isn{sgl\_k.sgl\_WIH}, with the level slot\\
\bottomrule
\end{tabular}
\end{center}
The rule \isn{sgb\_ex.sgb\_TI} reads: if $\Gamma \vdash W(x)$ and
$\Gamma \vdash x\NN$, and if, for every well-formed context $\Delta$
that derives everything $\Gamma$ derives and every $z$ with
$\Delta \vdash z\NN$, the judgment
$\Delta \vdash \forall j.\ \ri{\kc R}{z,j}{c(j)}$ gives
$\Delta \vdash c(z)$, then $\Gamma \vdash c(x)$; the motive $c$ is
well-formed in the extended language.  The other two rules~1 of the
table differ from it in the constant and, at $\Tl$ and $\Tq$, in the
level slot, where the body of $W(u, \cdot)$ carries an equality
guard on the level that the rule discharges by reflexivity at $u$.
The rules for the tables of $\ltk k$ take the constant as a
parameter.  Their introduction-side companions are stated at the
empty bound list, because they use rule (I) in its form without bound
premises; the two rules of the table above are stated at the empty
bound list as well.

Rules~3 and~4 of \cref{prop:kit}, the passages between $\Wri{\kc k}$
and \iga's atom $\Acc_D$, have no counterpart at the tables of this
section.  The headline sentences are stated in \iga's atom, and the
derivations reach that atom through the lemmas on guard sets and the
collapsing functions, not through rule~3.  The proof of
\cref{thm:veblen} and \cref{prop:calib} use the tool for the other
direction, induction along \iga's atom $\Acc_R$ in the host
(\isn{sgf\_hostG.sgv\_TI\_R}, \cref{lem:veb-ti}).

\subsubsection{What is not shown}
\label{app:four-not}

\begin{itemize}
\item The four derivations of \S\ref{app:four-pos} are described by
  their sources, their replacements and their stages; no line of a
  derivation is given.  The checked derivations are the facts named
  in the table of \S\ref{app:four-stmt}.
\item The proofs of the imported facts about stages, of the rank
  lemma and of the embedding \cref{app:four-lem-emb} are not
  transcribed.
\item Conjunct (b) is a statement about \iga and about nothing else:
  the theorem states no sentence that a host of this section does not
  derive, and for no pair of the hosts of this section does the
  theorem state that a sentence derived by one of them is not derived
  by the other.
\item In part~2 no sentence of the host at $\Tu$ quantifies over $k$.
\item No order type is attached to any of the four orders by a
  theorem of the development; \S\ref{sec:compare} says what is cited
  and what is argued.
\end{itemize}

\providecommand{\ctbG}[1]{G_{#1}}                           %
\providecommand{\ctbrho}{\rho}                              %
\providecommand{\ctbT}[2]{T_{\kc C}(#1, #2)}                %

\subsection{The consolidated table}
\label{app:ct-top}

This section treats \cref{thm:ctable} and \cref{thm:cderive} of
\S\ref{sec:table}. This section is a \emph{proof sketch} in the sense of the head of this
appendix: it restates each result with its hypotheses and its
Isabelle name, names the key lemma, and gives the structure of the
mechanized proof with each step tied to a named fact; it transcribes
no case of an induction.  The checked proof of each result is the
Isabelle fact named at the result.  The section also says how each proof differs
from the proofs that the appendix gives in full.
Appendix~\ref{app:ctable} describes the codes; this section
recalls only what the proofs use.

\subsubsection{The objects}
\label{app:ct-obj}

The constants are the numbers $k \ge 1000$ (\isn{rga.sc\_E\_def}).
From $k - 1000$ the definitions read a kind, the code of a template,
an arity $\ar(\kc k)$ and a rank $\lv(\kc k)$
(\isn{rga.sc\_ar\_def}, \isn{rga.sc\_rk\_def}); a rank is read as a
pair of a subrank and an order identifier. Fix a set $A$ of
\emph{assigned} identifiers and a family $R$ of comparison terms,
one for each rank.
\begin{itemize}
\item A code is \emph{well-formed for its kind} (\isn{rga.sc\_form})
  when its template field is the code of a term whose free variables
  are among the slots and one of two alternatives holds. Plain kind:
  the template is well-formed in the language of the table and
  mentions only constants of lower rank. Leveled kind: the
  identifier of the rank is in $A$, the arity is positive, the template is well-formed in the language of the table extended by the holes, and the
  template satisfies the template judgment at the constant's rank
  with the first slot as the level slot; the template of a leveled
  code may contain four \emph{holes}, placeholders for the constant
  itself, for its code as a numeral, for the code of its template
  with the other three holes filled (computed in HOL), and for the
  comparison term at its rank.
\item A code is \emph{void} when its kind is the void kind
  (\isn{rga.sc\_void}). A code is \emph{good}
  (\isn{rga.sc\_good}, an inductive definition) when it is
  well-formed for its kind and every constant that its template
  mentions is good or void. No void code is good.
\item The antecedent $\ante(\kc k, \vec t\,)$
  (\isn{rga.sc\_ante\_def}) is: for a good plain code, the template
  at the slots; for a good leveled code,
  $\Acc_{R_{\lv(\kc k)}}(t_1) \wedge{}$the template with its holes
  filled, at the slots; for every other code, and at a slot list of
  the wrong length, the false equation $0 = 1$.
\end{itemize}
Write $\ctbT{A}{R}$ for the table with these data and
$\ctbG{A}$ for the set of constants that are good or void
(\isn{rga.sc\_G}). The version $\Tc$ is $\ctbT{A_0}{R_0}$ with the
three identifiers and the package of \isn{rga.sc\_A0\_def} and
\isn{rga.sc\_P0\_def}. The version $\Tcq$ assigns the identifier of
the own-terms order in addition to those three identifiers
(\isn{rga.sc\_AQ}); its comparison term is $\ltq$ at the ranks of
the added identifier and that of $\Tc$ at every other rank
(\isn{rga.sc\_RQ}).

\subsubsection{The table theorem: \cref{thm:ctable}}
\label{app:ct-tab}

\noindent\textbf{\Cref{thm:ctable}}
(\isn{rga.sc\_tab}; \isn{rga.sc\_sound}, \isn{rga.sc\_consistent};
\isn{rga.sc\_extension}).
\vp{classical}
\emph{For every set $A$ of assigned identifiers:
\begin{enumerate}
\item at every order package with comparison terms $R$, the data
  $\ctbT{A}{R}$ form a table over the package;
\item at every valued order package, the host at $\ctbT{A}{R}$ is
  sound for the certificate evaluation, and
  $\emptyset \nhst{\ctbT{A}{R}} 0 = 1$;
\item let $R$ be the comparison terms of an order package, and let
  $T'$ be a table over some order package with the constants
  $\{k \mid k \ge 1000\}$ such that $T'$ and $\ctbT{A}{R}$ have the
  same arity and the same antecedent at every constant of
  $\ctbG{A}$. Let $\ctbrho$ replace every constant outside
  $\ctbG{A}$ by its void twin. If $\Gamma \hst{\ctbT{A}{R}} c$, then
  $\ctbrho\Gamma \hst{T'} \ctbrho c$; and if the terms of $\Gamma$
  and $c$ mention only constants of $\ctbG{A}$, then
  $\Gamma \hst{T'} c$.
\end{enumerate}
Both hosts of part~3 are hosts at the empty bound list.}

\smallskip
An order package here is the syntactic notion: closed, well-formed
comparison terms with their readings (\isn{sri\_ord}). Part~1 has
no hypothesis on $A$ and uses no well-foundedness fact. In part~3
the package of $T'$ is not constrained by a hypothesis of its own;
the agreement of antecedents at the good leveled constants
constrains it, because those antecedents contain the comparison
terms. The \emph{void twin} of a constant $\kc k$ is the void code
with the arity and rank of $\kc k$ and the code $k$ as its tag
(\isn{rga.sc\_vd}).

\pfsketch[ of part~1]
The conditions of Definition~\ref{def:table} are checked one by
one, each by cases on whether the code is good and, for a good
code, on its kind.
\begin{enumerate}
\item \emph{Bookkeeping.} The codes lie above \rga's operator codes.
  The antecedent commutes with substitution into the slots, because
  the free variables of a good template are among the slots and the
  antecedent $0 = 1$ of the other codes is closed. The antecedent is
  well-formed in the language of the table at well-formed slots.
  These steps are bookkeeping.
\item \emph{The guard condition and the accessibility condition},
  the two conditions with content. \emph{Guard condition}, at
  numeral slots. For a good leveled code: \emph{key lemma}
  (\isn{rga.sri\_gt\_inst}): the template judgment of the code, with
  the holes filled and instantiated at numeral slots, yields the
  guard judgment for the filled template at the rank of the constant
  and the level given by the first slot. The generated conjunct
  $\Acc_{R_{\lv(\kc k)}}(\bar n_1)$ is a well-formed term of \rga's
  language and is guarded for that reason, and the guard judgment of
  a conjunction follows from those of its conjuncts
  (\isn{sri\_cod.sgt\_gd\_and}). For a good plain code, the
  antecedent at numeral slots mentions only constants of lower rank
  (\isn{rga.sc\_ante\_pl}, \isn{rga.rku\_ok\_subf}), which the guard
  judgment admits. A code that is not good has the closed antecedent
  $0 = 1$, which mentions no constant. \emph{Accessibility
  condition.} A good leveled code satisfies the second alternative,
  because each of its antecedents begins with the generated conjunct
  $\Acc_{R_{\lv(\kc k)}}(t_1)$. Every other code satisfies the
  third: a good plain code by the same scan, and a code that is not
  good because $0 = 1$ mentions no constant.
\end{enumerate}

\paragraph{Difference from the tables of the proofs given in full.}
The tables of the sections that give proofs in full are shown to be
tables one by one, each with its own antecedents (for instance
$\Tv$ in \S\ref{app:veb-part1} and $\Ttr$ in \S\ref{app:tr-table});
the criterion used there for tables without self-mention
(\S\ref{app:s4-scan}) is the plain case above. Here one proof
covers every good code, and each leveled constant qualifies through
a conjunct that the table generates. No kind of constant qualifies
through a well-foundedness fact of HOL about its order; the theory
records, as the reason for this choice, that with such a kind
goodness would depend on a property of the package and not on the
code alone.

\pfsketch[ of part~2]
The soundness theorem (\cref{thm:sound}; \isn{rga.sgf\_sound}) and
its consistency corollary (\isn{sgf\_hostv.sgf\_consistent}) at the
table of part~1. Each is one line.

\pfsketch[ of part~3]
\emph{Key lemma} (\isn{sri\_mor.sri\_mor\_entails}). A
\emph{morphism} from a table $T$ to a table $T'$ is a renaming
$\ctbrho$ of constants that is the identity outside the constants of
$T$, maps constants of $T$ to constants of $T'$, preserves arities,
and commutes with the antecedents:
$\ctbrho(\ante_T(\kc k, \vec t\,)) = \ante_{T'}(\ctbrho\kc k,
\ctbrho\vec t\,)$. No injectivity is assumed, and ranks and
packages are not compared. If $\ctbrho$ is a morphism and
$\Gamma \hst{T} c$, then $\ctbrho\Gamma \hst{T'} \ctbrho c$. The
proof is an induction on the valid proof list: every step of the
host at $T$, renamed, is a step of the host at $T'$. The cases are
the rules of \rga, the rules for the extended language, number
induction, rule (I), rule (E), and the fixed-point rule; in the case
of the fixed-point rule the renaming preserves positivity of the
body. A term that mentions only constants fixed by the renaming is
fixed by it.

The proof of part~3 (\isn{rga.sri\_ext\_entails}, a statement for
two arbitrary tables and a set $G$ of constants) shows that the
renaming to void twins is a morphism (\isn{rga.sri\_ext\_mor}). Its
hypotheses, beyond the agreement on $G$, are discharged at the
consolidated table as follows.
\begin{itemize}
\item \emph{Closure under mention} (\isn{rga.sc\_ante\_closed}):
  every antecedent of $\ctbT{A}{R}$ at slots that mention only
  constants of $\ctbG{A}$ (in particular at variable slots) mentions
  only constants of $\ctbG{A}$. For a good code the property is the
  second clause of goodness, together with the constant itself, which
  is good, and the closed comparison term; every other code has the
  antecedent $0 = 1$.
\item \emph{Twins}: the void twin of a constant outside $\ctbG{A}$
  is void, hence in $\ctbG{A}$, has the same arity, and has the same
  antecedent $0 = 1$, because no void code is good.
\end{itemize}

\paragraph{Assigning a further identifier.}
The use that \S\ref{sec:table} makes of part~3 is the passage from a
version to a version with more assigned identifiers whose package
agrees with the old one at the ranks of the old identifiers
(\isn{rga.sc\_assign\_ext\_wft}, \isn{rga.sc\_assign\_id}). A code
that is good in the first version is good in the version with more
assigned identifiers, with
the same antecedent, and a void code is void in every version, so
the version with more assigned identifiers satisfies the hypotheses
of part~3. A sentence
of \rga's language mentions no table constant and is carried over
unchanged.

\paragraph{Goodness is primitive recursive.}
\vp{classical} If membership in $A$ is primitive recursive, so is
goodness in the version $A$ (\isn{rga.n2pr\_sc\_good}). A constant
mentioned by a template has a smaller code than the constant of the
template (\isn{rga.sc\_mention\_lt}), so goodness of $k$ is computed
by $k + 1$ iterations of one step that fills a finite table of the
answers for the codes up to $k$. This fact is the sentence ``primitive
recursive when that set is'' of \S\ref{sec:table}.

\subsubsection{The derived sentences: \cref{thm:cderive}}
\label{app:ct-der}

\noindent\textbf{\Cref{thm:cderive}}
(\isn{rga.scl\_WF\_gamma0}, \isn{rga.scl\_WF\_bh},
\isn{rga.scl\_WF\_otk}, \isn{rga.scl\_WF\_omega\_P0},
\isn{rga.scc\_ConIGA}; \isn{rga.scq\_acc\_all},
\isn{rga.sgsc\_WF}).
\vp{derived, in the hosts at $\Tc$ and $\Tcq$}
\emph{From no hypothesis, the host at $\Tc$ derives $\WF(\ltv)$,
$\WF(\ltbh)$, $\WF(\ltk k)$ for every number $k \ge 1$, $\WF(\ltw)$
and $\ConIGA$, and the host at $\Tcq$ derives
$\forall x.\,\Acc_{\ltq}(x)$ and $\WF(\ltq)$. Both hosts are hosts at the empty
bound list. The quantification over $k$ is in HOL: there is one
derivation for each $k$.}

\pfsketch
No derivation is new. Each sentence is the sentence that the main
text derives at a table of its own
(\cref{thm:veblen,thm:four,thm:conIGA}), obtained again at the
consolidated table by one of three routes; $\WF(\ltq)$ at $\Tcq$
follows from the accessibility sentence there (last row). The mechanization checks,
for each of the three routes, that the sentence obtained is the same term as the one
derived there.

\begin{center}
\small
\begin{tabular}{@{}llp{0.52\linewidth}@{}}
\toprule
sentence & route & how\\
\midrule
$\WF(\ltv)$ at $\Tc$ & instance
  & the derivation of \cref{thm:veblen}, which is stated in a locale
    that fixes a table only through membership, arity and
    antecedent equations (\isn{sgv\_ex.sgv\_WF\_gamma0}), at a plain
    code whose template is the antecedent of $\kc V$\\
$\ConIGA$ at $\Tc$ & instance
  & the derivation of \cref{thm:conIGA}, in its locale
    (\isn{c3\_ex.c3\_ConIGA}), at two plain codes of rank $0$ whose
    templates are the two antecedents of $\Ttr$\\
$\forall x.\,\Acc_{\ltq}(x)$ at $\Tcq$ & instance
  & the kit of the own-terms table
    (\isn{sgq\_lkf.sgq\_acc\_all\_lk}), whose locale states the
    antecedent of its leveled constant with the accessibility
    conjunct, at a leveled code of a rank with the own-terms
    identifier and three plain codes of a higher rank\\
$\WF(\ltbh)$, $\WF(\ltk k)$ at $\Tc$ & morphism
  & from the derivations at the universal table
    (\isn{rga.sgu\_WF\_bh}, \isn{rga.sgu\_WF\_otk}) by the key lemma
    of \S\ref{app:ct-tab}\\
$\WF(\ltw)$ at $\Tc$ & restated kit
  & the kit of the table $\Tl$, restated with the accessibility
    conjunct (\isn{rga.scl\_WF\_omega\_tab})\\
$\WF(\ltq)$ at $\Tcq$ & from accessibility
  & at every host, a derivation of $\forall x.\,\Acc_{\ltq}(x)$ from
    no hypothesis gives one of $\WF(\ltq)$
    (\isn{sgf\_host.sgcw\_WF\_T}); applied to the accessibility
    sentence at $\Tcq$ of the third row (\isn{rga.sgsc\_WF}), as
    part~4 of \cref{thm:four} applies it at $\Tq$\\
\bottomrule
\end{tabular}
\end{center}

\emph{The morphism from the universal table}
(\isn{rga.sc\_contains\_univ\_wft}). A renaming of the constants of
$\Tu$ is defined by recursion on the rank in $\Tu$: a constant of
$\Tu$ with a qualifying template goes to the plain code with the
renamed template, the same arity and rank, and the old code as tag;
every other constant of $\Tu$ goes to a void code. The renaming is a
morphism from $\Tu$ to the consolidated table at every order package
and every $A$ (\isn{rga.sc\_u\_mor}), so the key lemma carries every
judgment of the host at $\Tu$ over, and a sentence of \rga's
language unchanged.

\emph{The restated kit.} The morphism route from $\Tl$ is not
available, and the mechanization records the one condition that
fails: the commutation with the antecedent at the self-mentioning
constant $\kc K$. The consolidated table admits self-mention only
at a leveled code, and the antecedent of a leveled code begins with
the generated conjunct $\Acc_{\ltn}(u)$, which the antecedent of
$\kc K$ in $\Tl$ does not have; a plain code does not mention itself,
by \isn{rga.sc\_mention\_lt}. The kit of $\Tl$ is therefore stated
a second time in a locale whose antecedent of $\kc K$ has the
conjunct (\isn{scl\_ex}). The locale of the kit of $\Tl$ uses the
antecedent of $\kc K$ only through one introduction rule and its
projections. With the conjunct, the introduction rule supplies
$\Acc_{\ltn}(u)$ from $u\NN$ by accessibility of every number in
the order of the numbers (\isn{sgf\_host.sc\_acc\_num}), and the
projections drop the conjunct. The restated locale is thereby an
instance of the locale of the kit of $\Tl$ (\isn{scl\_ex.scl\_ex\_sgl\_ex},
\isn{scl\_fin.scl\_fin\_sgl\_fin}), and the derivation at $\Tl$
applies. The instance takes for $\kc K$ a leveled code at a rank
with the identifier of the order of the numbers and for the other
three constants plain codes of a higher rank with that identifier.
The restated kit is the one place of \cref{thm:cderive} where the generated
conjunct changes a proof.

\paragraph{The remarks after the theorem.}
\vp{classical} The separation at $\Tc$ (\isn{rga.scc\_separation}:
the host at $\Tc$ derives $\ConIGA$, \iga does not, and every
judgment of \iga is a judgment of the host at $\Tc$) combines the
derivation above with second incompleteness for \iga and the inclusion of \iga in every host (\cref{thm:empty}, proved in
\S\ref{app:s4-empty}); neither of those
two proofs is transcribed here. The separation at $\Tcq$
(\isn{rga.sgsc\_separation}: the host at $\Tcq$ derives $\WF(\ltq)$,
\iga does not, and every judgment of \iga is a judgment of the host
at $\Tcq$) combines \isn{rga.sgsc\_WF} with the non-derivability in
\iga of part~4 of \cref{thm:four} (\isn{gi.sgs\_not\_WF\_sgq},
\S\ref{app:four-top}) and the same inclusion of \iga; the statement has the form of
\isn{rga.sgs\_separation\_q} with the host at $\Tcq$ in the place of
the host at $\Tq$. The termination sentence at $\Tcq$
(\isn{rga.sgcw\_B87W\_sc}) follows from the same accessibility
sentence by \isn{sgf\_host.sgcw\_lit\_of\_accT}, as at $\Tq$
(\S\ref{app:cmp-top}). The development also carries
$\WF(\ltw)$ from $\Tc$ to $\Tcq$ by the passage to a further
identifier (\isn{rga.scq\_WF\_omega}); \cref{thm:cderive} does not
list that fact.

\paragraph{Second incompleteness at $\Tu$, $\Tc$ and $\Tcq$.}
\vp{classical} The three statements of \S\ref{sec:table}
(\isn{rga.hgt\_rku\_goedel2}, \isn{rga.hgt\_P0\_goedel2},
\isn{rga.hgt\_Q\_goedel2}) are instances of part~3 of \cref{thm:g2}
as \S\ref{app:tr-g2} states it (\isn{sri\_tab\_rev.hgt\_goedel2\_tab}).
Each of the three tables is a table with primitive recursive coders
over a valued order package: $\Tu$ over the numeral package, $\Tc$
and $\Tcq$ by the fact on goodness above and the instance of the
locale of coded tables (\isn{rga.sgd\_tab\_re}; at $\Tc$ with its valued package,
\isn{rga.sgd\_P0\_tab\_rev}, and likewise at $\Tu$ and $\Tcq$). No hypothesis remains in the three
statements: the consistency of each host is \cref{thm:sound} at the
valued package. The indices of the three statements are given by an
existential and are not written out.

\paragraph{Difference from the proofs given in full.}
The content of the theorem is that each of these derivations is stated
for an abstract table, of which the derivation uses a few membership, arity and
antecedent equations, and so runs at any codes with those
antecedents. The only argument that is carried out again is the
introduction rule of the restated kit.

\paragraph{Facts taken from other developments.}
The derivations at the tables of the main text are those of
\cref{thm:veblen} (\S\ref{app:veb}), \cref{thm:four}
(\S\ref{app:four-top}) and \cref{thm:conIGA}
(\S\ref{app:tr-conIGA}); the
soundness theorem is \cref{thm:sound} (\S\ref{app:pf-sound}). Cited without proof:
\isn{rga.gi\_goedel2\_ConIGA} ($\emptyset \nigad \ConIGA$), from the
development of \iga.

\subsubsection{What is not shown}

\begin{itemize}
\item Second incompleteness at $\Tu$, $\Tc$ and $\Tcq$ is stated at
  indices given by an existential. The consolidated table is an
  instance of the locale of coded tables (\isn{rga.sgd\_tab\_re}; at
  $\Tc$ and $\Tcq$, \isn{rga.sgd\_P0\_tab\_re} and
  \isn{rga.sgd\_Q\_tab\_re}), and the index interface for the checker
  has indices there; what is not built at these tables is a triple of
  indices written out, as at a finite list of constants, and so no
  consistency sentence of these hosts is printed as one term.
\item Part~3 of \cref{thm:ctable} and the derivations of
  \cref{thm:cderive} are at the empty bound list.
\item The family of \S\ref{sec:family} and the level table of
  \S\ref{sec:level} are not obtained inside the consolidated table.
  One kind of code is reserved for a truth constant for the whole
  system; nothing is built for that kind, and its codes have the antecedent
  $0 = 1$.
\item Part~3 of \cref{thm:ctable} compares tables with the same set
  of constants; part~3 says nothing about a table with other constants,
  and part~3 is not a statement that the version with more assigned
  identifiers derives no further sentence of the language of the
  other version.
\end{itemize}

\providecommand{\trtR}{\Vdash}                              %
\providecommand{\trtV}[2]{\mathsf{V}(#1, #2)}               %
\providecommand{\trtP}[3]{\langle #1, #2, #3\rangle}        %
\providecommand{\trtHyp}[2]{\mathsf{Hyp}(#1, #2)}           %
\providecommand{\trtGd}[1]{\mathsf{Gd}(#1)}                 %
\providecommand{\trtCl}[2]{\mathsf{Cl}(#1, #2)}             %
\providecommand{\trtsub}[2]{#2[#1]}                         %
\providecommand{\trtNd}[2]{\mathsf{Nd}(#1, #2)}             %
\providecommand{\trtTab}[1]{\mathsf{Tab}(#1)}               %
\providecommand{\trtCit}[2]{\mathsf{Cit}(#1, #2)}           %
\providecommand{\trtOk}[2]{\mathsf{Ok}_{#1}(#2)}            %
\providecommand{\trtFire}[2]{\mathsf{Fire}_{#1}(#2)}        %
\providecommand{\trthr}{\mathsf{hr}}                        %
\providecommand{\trtctx}{\mathsf{ctx}}                      %
\providecommand{\trtconc}{\mathsf{conc}}                    %
\providecommand{\trtDet}{\mathsf{Det}}                      %
\providecommand{\trtPrc}{\mathsf{Prc}}                      %
\providecommand{\trtchk}{\mathsf{chk}}                      %

\subsection{\iga's consistency sentence at the truth-constant table}
\label{app:tr-conIGA}

This subsection proves \cref{thm:conIGA}.  Part~1 is a derivation
inside the host at the truth-constant table $\Ttr$; the derivation
is long, and the text gives its plan first.

\paragraph{Plan.}
\iga's checker reads a coded proof as a coded list of
\emph{nodes}; a node holds a coded hypothesis list and a coded
conclusion, and the checker accepts a list when at every position one
of its \emph{detectors} fires, one detector for each rule of \iga.
The derivation shows by an induction inside the host, along the code
of the list, that every node of an accepted list is \emph{true}: for
every coded substitution $z$ that closes the node, if all hypotheses
of the node are true under $z$ then the conclusion is true under
$z$ (\S\ref{app:tr-node}).  ``True'' is \iga's truth term $\Tr$
applied to a code.  The conditional ``if all hypotheses are true'' is
a rule-implication at the constant $\kc H$.  The induction step has
one case, called an \emph{arm}, for each detector
(\S\ref{app:tr-arms}); the arms use three facts about $\Tr$ which are
called the \emph{kit facts} (\S\ref{app:tr-kitfacts}).  A proof of
$0 = 1$ from no hypothesis then has a first node without hypotheses
whose conclusion, the code of $0 = 1$, is true, and the truth of that
code is refuted (\S\ref{app:tr-fold}).

\paragraph{Isabelle names in this subsection.}
The conventions of the head of this appendix apply.  The derivations
inside the host are proved in the locale \isn{c3\_exG} (defined
below), and their names carry the qualifier \isn{c3\_exG.}.  Facts of
\rga with a name that starts with \isn{c3} are proved in the context
\isn{rga} of the same session (\isn{SIGA\_Truth0}) and carry the
qualifier \isn{rga.}.  A fact that this subsection calls
\emph{imported} is a fact of the \iga development; its proof is not
transcribed here.

\subsubsection{The table and the two entailments}
\label{app:tr-table}

The truth-constant table $\Ttr$ has the constants $\kc U$, with the
code $10$, and $\kc H$, with the code $11$.  The arities are $1$ and
$2$, both ranks are $0$, and the order package is the numeral
package.  The antecedents are (\isn{rga.c3\_ante\_def},
\isn{rga.c3\_ar\_def})
\[
  \ante(\kc U, d) = \Tr \cdot d,
  \qquad
  \ante(\kc H, z, h) = \trtHyp{z}{h},
\]
where $\trtHyp{z}{h}$ is the formula of \rga, defined in the \iga
development (\isn{rga.HypT}), that reads the coded list $h$ position by
position and says that the image of every entry under the coded
substitution $z$ is true.  The notation of this subsection for the
truth term is as follows.  The truth term $\Tr$ is the fixed point of
a positive body (\isn{rga.trPhi}) and is applied to coded triples
$\trtP{q}{c}{r}$, called \emph{points}.  The point with $q = 0$ says
that the term coded by $c$ has the value $r$, and
$\trtV{c}{r}$ abbreviates $\Tr \cdot \trtP{0}{c}{r}$; a formula is
true when its code has the value $1$.  The points with $q = 1$ speak
about the head of the coded term in the same way.  For a coded
substitution $z$ and a code $c$, $\trtsub{z}{c}$ is the code that
\rga's coded substitution function computes (\isn{rga.iSubM}).

\begin{lem}[The table; \isn{rga.c3\_tab\_lv}, \isn{rga.c3\_tab},
\isn{rga.c3\_host}, \isn{rga.c3\_sound}, \isn{rga.c3\_consistent}]
\label{lem:tr-tab}
\vp{classical}
The data of $\Ttr$ form a table over every order package.  The host
at $\Ttr$ over the numeral package is sound for its certificate
evaluation and does not derive $0 = 1$ from no hypothesis.
\end{lem}

\paragraph{Proof.}
The mechanized proof uses the criterion for tables with a level map
(\isn{rga.sri\_tab\_lvI}).  The bookkeeping conditions hold because the
codes $10$ and $11$ lie above \rga's operator codes, because $\Tr$ is
closed, so that a substitution commutes with both antecedents, and
because both antecedents are well-formed terms of \rga when the slots
are.  The scan condition holds because the antecedents mention no
table constant beyond the constants that the slots mention.  The
numeral package is valued (\isn{rga.sri\_ordv\_num}), so
\cref{thm:sound} applies (\isn{rga.sgf\_sound}) and gives soundness;
consistency is the instance of \isn{sgf\_hostv.sgf\_consistent}.

\medskip
The derivation of $\ConIGA$ is proved for a class of hosts that
contains the host at $\Ttr$.

\begin{defi}[The setting; locales \isn{sgf\_hostG0}, \isn{c3\_exG},
\isn{c3\_ex}]
\label{def:tr-setting}
A \emph{host with \iga's fixed-point rule} (\isn{sgf\_hostG}) is a
host at a table, with any extra rule, whose entailment is closed
under the following rule (\isn{sgv\_ir\_gfix\_iga}): the fixed-point
rule of \S\ref{sec:bg} at bodies $\Phi$ that are well-formed terms of
\rga and positive in \iga's sense (\isn{rga.posP}), with a motive that is
any well-formed term of the extended language.  The locale
\isn{sgf\_hostG0} fixes the empty bound list.  The locale
\isn{c3\_exG} is \isn{sgf\_hostG0} together with two constants
$\kc U, \kc H \in E$ with $\ar(\kc U) = 1$, $\ar(\kc H) = 2$ and the
two antecedent equations displayed above.  The locale \isn{c3\_ex} is
the same over the host of the paper, whose extra rule is the
fixed-point rule with the grammar of \S\ref{sec:veblen}.
\end{defi}

The host of the paper is a host with \iga's fixed-point rule
(\isn{sgf\_host.sgf\_ir\_gfix}, \isn{sri\_tab.sgf\_iga\_pos\_incl}), so \isn{c3\_ex} is
an instance of \isn{c3\_exG}, and the host at $\Ttr$ is an instance
of \isn{c3\_ex} (\isn{rga.c3\_T}).  In the rest of this subsection
$\vdash$ is the entailment of a host of the locale \isn{c3\_exG},
$\rgad$ is \rga's entailment and $\igad$ is \iga's.

The fold uses a great number of derivations of \rga and of \iga that
the \iga development has checked.  Two devices move such derivations
into the host.  The first is the \emph{restricted entailment}
(\isn{sri\_host.sgv\_entR}):
\[
  \Gamma \trtR c \quad\text{iff}\quad \Gamma \vdash c \text{ and $c$ is a well-formed term of \rga.}
\]
The context $\Gamma$ is not restricted and may contain
rule-implications.

\begin{lem}[The restricted entailment is a calculus with \iga's
fixed-point rule; \isn{sgf\_hostG.sgv\_gcalc\_gfix},
\isn{sgf\_hostG.sgv\_iga\_incl}]
\label{lem:tr-entR}
\vp{classical}
In a host with \iga's fixed-point rule, the relation $\trtR$
satisfies every rule of \rga and \iga's fixed-point rule; in the
terms of the \iga development, $\trtR$ is a model of the locale
\isn{gcalc\_gfix}.  Consequently $\Gamma \igad c$ implies
$\Gamma \vdash c$.
\end{lem}

\paragraph{Proof.}
The rules of \rga hold for the host's entailment at all terms of the
extended language (\S\ref{sec:host}), and each rule of \rga concludes
a well-formed term of \rga from premises of that kind, which gives
\isn{sri\_host.sgv\_gcalc}.  The fixed-point rule at the restricted entailment
is the instance of the closure rule of \cref{def:tr-setting} at a
motive of \rga (\isn{sgf\_hostG.sgv\_ir\_gfix\_par}).  The inclusion of \iga is
the imported theorem that \iga's entailment is the least calculus
with the fixed-point rule (\isn{gcalc\_gfix.gi\_embed}).

\medskip
The \iga development proves many of its theorems once for every model
of \isn{gcalc\_gfix}.  By \cref{lem:tr-entR} each such theorem holds
of $\trtR$ at host contexts.  The second device moves a judgment
with a fixed premise list to an arbitrary host context.

\begin{lem}[Transport; \isn{c3\_exG.c3\_cut\_list},
\isn{c3\_exG.c3\_viaL}, \isn{c3\_exG.c3\_viaG}]
\label{lem:tr-via}
\vp{classical; admissible rules of the host}
Let $a_1, \dots, a_n$ and $c$ be well-formed terms of \rga and let
$\Gamma$ be a host context with $\Gamma \vdash a_i$ for every $i$.
\begin{enumerate}
\item If $a_1, \dots, a_n, \Gamma \vdash c$ then $\Gamma \vdash c$.
\item If $a_1, \dots, a_n \rgad c$ then $\Gamma \vdash c$.
\item If $a_1, \dots, a_n \trtR c$ then $\Gamma \vdash c$.
\end{enumerate}
\end{lem}

\paragraph{Proof.}
Part~1 is an induction on the list with weakening and cut.  For
part~2, the \rga judgment is a judgment of \iga
(\isn{gi.entails\_embed}, imported), hence a host judgment by
\cref{lem:tr-entR}; weaken that judgment to
$a_1, \dots, a_n, \Gamma$ and apply part~1.  Part~3 is part~1 after
weakening.

\medskip
Almost every step of the fold has the following form: an \rga lemma
is stated at a context that is a list of formulas, and part~2 moves
the lemma to the host context at hand.  The text below says ``by the
\rga fact~\isn{X}'' for such a step and treats the passage as
bookkeeping.  Three further admissible rules of the host are used at
host contexts whose formulas may be rule-implications; the second
and the third are the places where the fold leaves \rga's calculus.

\begin{lem}[Quantifiers and induction at host contexts;
\isn{kS.sgv\_wpI\_allW}, \isn{c3\_exG.c3\_exE},
\isn{c3\_exG.c3\_find}]
\label{lem:tr-ind}
\vp{classical; admissible rules of the host}
Let $\Gamma$ be a context of well-formed terms of the extended
language.
\begin{enumerate}
\item (Universal introduction, extension form.)  If
  $\Delta \vdash b[j]$ for every context $\Delta$ of well-formed
  terms that derives every judgment of $\Gamma$ and every
  well-formed term $j$ of \rga with $\Delta \vdash j \NN$, then
  $\Gamma \vdash \forall x.\,b$.
\item (Existential elimination.)  If
  $\Gamma \vdash \exists x.\,b$ with $b$ a term of \rga, and
  $v_j \NN,\ b[v_j],\ \Gamma \vdash c$ for a variable $v_j$ that is
  not free in $\Gamma$, then $\Gamma \vdash c$.
\item (Course-of-values induction.)  Let $B$ be a well-formed term
  of the extended language and $\Gamma \trtR z \NN$.  Suppose that
  for every extension $\Delta$ of $\Gamma$ and every $x$ with
  $\Delta \trtR x \NN$ the following holds: if $\Theta \vdash B[y]$
  for every extension $\Theta$ of $\Delta$ and every $y$ with
  $\Theta \trtR y \NN$ and $\Theta \trtR y < x$, then
  $\Delta \vdash B[x]$.  Then $\Gamma \vdash B[z]$.
\end{enumerate}
\end{lem}

\paragraph{Proof.}
Part~1 is the universal introduction of the host
(\S\ref{sec:host}) at a fresh variable, restated so that the body
is derived at every extension.  Part~2: \rga's existential quantifier
$\exists x.\,b$ is $\neg \forall x.\,\neg b$, and the rule follows
from the host's rule for a negated universal and double negation
(\isn{sri\_host.sgf\_rp\_not\_allE}).  Part~3: by part~1 the goal is
$B[j]$ at an extension; the host's transfinite induction of
\S\ref{sec:veblen} (\isn{sgf\_hostG.sgv\_TI}) is applied along
\iga's accessibility atom of the order of the numbers, which the host
derives at every number (\isn{sgf\_hostG.sgv\_acc\_all\_ltOp}).  The motive $B$
may contain rule-implications, because the motive of that induction
ranges over the extended language.  The passage between the
comparison term and the order term is bookkeeping
(\isn{rga.ltOp\_of\_lt}).

\subsubsection{The kit facts}
\label{app:tr-kitfacts}

The arms use three facts about the truth term: determinacy together
with the forward head step (K1), the converse head step (K2), and a
congruence (K3).  K1 and K3 are theorems of the \iga development
about every calculus with \iga's fixed-point rule and hold in the
host through \cref{lem:tr-entR}; no rule of the host beyond \iga's
rules is used in their proofs, and no bivalence of the truth term.
K2 is derived in the host with rules (I) and (E) at $\kc U$.

Write $\trtDet[j]$ for the determinacy motive of the \iga
development at the point $j$ (\isn{rga.trDetM}), a formula of \rga that
says that the point $j$ has at most one value, and
$\trthr(c)$ for the coded head reduction (\isn{rga.iHeadRedC}):
$\trthr(c) = \mathrm{S}\,c'$ says that the term coded by $c$ reduces
by one head step to the term coded by $c'$, and $\trthr(c) = 0$ that
no head step applies.

\begin{lem}[K1: determinacy and the forward head step;
\isn{c3\_exG.c3\_det}, \isn{c3\_exG.c3\_D\_det},
\isn{c3\_exG.c3\_H\_fwd}]
\label{lem:tr-K1}
\vp{classical; admissible rules of the host}
Let $j$, $c$, $c'$, $v$, $w$, $r$ be well-formed terms of \rga that
$\Gamma$ derives to be numbers.
\begin{enumerate}
\item If $\Gamma \vdash \Tr \cdot j$ then
  $\Gamma \vdash \trtDet[j]$.
\item If $\Gamma \vdash \trtV{c}{v}$ and $\Gamma \vdash \trtV{c}{w}$
  then $\Gamma \vdash w = v$.
\item If $\Gamma \vdash \trthr(c) = \mathrm{S}\,c'$ and
  $\Gamma \vdash \trtV{c}{r}$ then $\Gamma \vdash \trtV{c'}{r}$.
\end{enumerate}
\end{lem}

\paragraph{Proof.}
Part~1 is \cref{lem:tr-via}(3) at the premise list
$\Tr \cdot j,\ j \NN$ applied to the following imported theorem
(\isn{gcalc\_gfix.g\_tr\_ind\_rga}): in every calculus with \iga's
fixed-point rule, the truth term admits ground induction at a motive
of \rga whose closure under the truth body is a derivation of \rga.
The motive is $\trtDet$ and the closure is the imported \rga
derivation \isn{rga.trd\_closure}.  Part~2 follows from part~1 at the
point $\trtP{0}{c}{v}$ by the \rga fact \isn{rga.trDetM\_E}.  Part~3 is
the same induction at the head-step motive (\isn{rga.hsM}, with the
imported closure \isn{rga.hs\_closure}; the host form is
\isn{c3\_exG.c3\_hs}) followed by the \rga fact \isn{rga.hs\_final}.

\begin{lem}[K3: congruence; \isn{c3\_exG.c3\_C\_swap},
\isn{c3\_exG.c3\_app\_swap}]
\label{lem:tr-K3}
\vp{classical; admissible rules of the host}
\begin{enumerate}
\item Let $\Gamma$ derive that $z$, $k$, $c$, $a$, $b$, $v$, $r$ are
  numbers, that $z$ satisfies the guard $\trtGd{z}$ defined in
  \S\ref{app:tr-node}, that the updates $z[k := a]$ and
  $z[k := b]$ pass the test for coded substitutions with well-formed
  entries (\isn{rga.sigWfChk}), and that $c$ is the code of a well-formed
  term (\isn{rga.iWft}).  If under $z[k := a]$ and under $z[k := b]$ the
  variable $k$ has the same value $v$,
  \[
    \Gamma \vdash \trtV{\trtsub{z[k := a]}{\lceil v_k\rceil}}{v}
    \quad\text{and}\quad
    \Gamma \vdash \trtV{\trtsub{z[k := b]}{\lceil v_k\rceil}}{v},
  \]
  and $\Gamma \vdash \trtV{\trtsub{z[k := a]}{c}}{r}$, then
  $\Gamma \vdash \trtV{\trtsub{z[k := b]}{c}}{r}$.
\item Let $\Gamma$ derive that $z$, $f$, $a$, $b$, $n$, $r$ are numbers, that $z$ satisfies the guard $\trtGd{z}$, that $f$ is the code of a well-formed term, and that $a$ and $b$ are genuine codes of well-formed terms (\isn{rga.iWft}, \isn{rga.iIsCode}) with a common value: $\Gamma \vdash \trtV{a}{n}$ and $\Gamma \vdash \trtV{b}{n}$.
  If $\Gamma$ derives that the coded application of
  $\trtsub{z}{f}$ to $a$ has the value $r$, then $\Gamma$ derives
  that the coded application of $\trtsub{z}{f}$ to $b$ has the value
  $r$.
\end{enumerate}
\end{lem}

\paragraph{Proof.}
Part~1 is \cref{lem:tr-via}(3) applied to the imported congruence
theorem of the \iga development
(\isn{gcalc\_gfix.g\_tr\_cong\_swap\_img}), which holds in every
calculus with \iga's fixed-point rule.  Part~2 writes both
applications as images of one code at a fresh key under two updates
of $z$ (the \rga fact \isn{rga.c3\_app\_pre}), applies part~1, and reads
the result back (\isn{rga.c3\_app\_post}).

\medskip
The converse head step is the one kit fact whose derivation uses the
rule-implication.  The reason is the shape of its proof: an
induction along the code $c$ whose motive speaks of the truth of an
arbitrary point as a hypothesis.  In \iga with bivalence of the truth
term that hypothesis is the antecedent of an implication with a
decided antecedent; here the hypothesis is the antecedent of a
rule-implication at $\kc U$.  The motive is (\isn{c3\_exG.c3HbB},
\isn{c3\_exG.c3HbM})
\[
  M[x] \;\equiv\; \forall u.\;
    G_1 \to \bigl(G_2 \to \bigl(G_3 \to
      \ri{\kc U}{u}{\Tr \cdot \trtP{u_1}{x}{u_3}}\bigr)\bigr),
\]
where $u$ is read as a triple $\trtP{u_1}{u_2}{u_3}$ and the three
guards are the formulas of \rga
\[
  G_1 \equiv \text{``$x$ is a genuine code'' (\isn{rga.iIsCode})},\qquad
  G_2 \equiv \trthr(x) = \mathrm{S}\,u_2,\qquad
  G_3 \equiv u_1 \le 1 .
\]
In words: if $x$ reduces by a head step to $u_2$ and the point
$u = \trtP{u_1}{u_2}{u_3}$ is true, then the point
$\trtP{u_1}{x}{u_3}$ is true.  The three arrows are implications of
\rga; \rga derives each guard to be decided (\isn{rga.c3\_guards\_B}),
and an implication with a decided antecedent has its usual
introduction rule (\isn{kS.ir\_impI\_bool}) and modus ponens
(\isn{kS.ir\_mp}).

\begin{lem}[K2: the converse head step;
\isn{c3\_exG.c3\_hb\_all}, \isn{c3\_exG.c3\_H\_bwd}]
\label{lem:tr-K2}
\vp{classical; admissible rules of the host}
Let $\Gamma$ be a context of well-formed terms of the extended
language.
\begin{enumerate}
\item If $\Gamma \trtR z \NN$ then $\Gamma \vdash M[z]$.
\item If $\Gamma \trtR c \NN$, $\Gamma \trtR c' \NN$,
  $\Gamma \trtR r \NN$, $\Gamma$ derives that $c$ is a genuine code,
  $\Gamma \vdash \trthr(c) = \mathrm{S}\,c'$ and
  $\Gamma \vdash \trtV{c'}{r}$, then $\Gamma \vdash \trtV{c}{r}$.
\end{enumerate}
\end{lem}

\paragraph{Proof.}
Part~1 is \cref{lem:tr-ind}(3) at the motive $M$.  The rows of the
host that the step uses are the following; the remaining steps are
facts of \rga, moved by \cref{lem:tr-via}.
\begin{center}
\small
\begin{tabular}{@{}lll@{}}
\toprule
name & rule & side conditions\\
\midrule
(I) & from $\Gamma \vdash t \NN$ and $\Tr \cdot t, \Gamma \vdash b$
   infer $\Gamma \vdash \ri{\kc U}{t}{b}$ &
   $b$ in the extended language\\
(E) & from $\Gamma \vdash \ri{\kc U}{t}{b}$ and
   $\Gamma \vdash \Tr \cdot t$ infer $\Gamma \vdash b$ & \\
($\to$I) & from $\Gamma \vdash g \BB$ and $g, \Gamma \vdash b$ infer
   $\Gamma \vdash g \to b$ & \\
($\exists$E) & \cref{lem:tr-ind}(2) & \\
($\vee$E) & case distinction on a derived disjunction & \\
\bottomrule
\end{tabular}
\end{center}
The antecedent of $\kc U$ at the slot $t$ is $\Tr \cdot t$ by the
antecedent equation of the locale.  Fix an extension $\Delta$ and
$x$ with $\Delta \trtR x \NN$, and let (IH) be the induction
hypothesis of \cref{lem:tr-ind}(3).  By \cref{lem:tr-ind}(1) let $u$
be a term with $u \NN$ in the context.  Write $q, c', r$ for the
three components of $u$, $t$ for the code of the function part of
the application that $x$ codes (\isn{rga.hrK1T}), and $\Theta$ for the
context $\Tr \cdot u,\ G_3,\ G_2,\ G_1,\ \Delta$ (with $u \NN$).
\begin{center}
\small
\begin{tabular}{@{}rlll@{}}
\toprule
 & judgment & rule & from\\
\midrule
1 & $\Theta \vdash \Tr \cdot u$ & (hyp) & \\
2 & $\Theta \vdash \Tr \cdot \trtP{q}{c'}{r}$ &
   \rga, \isn{rga.c3\_pt\_round} & 1\\
3 & $\Theta \vdash D \vee \neg D$, \ $D \equiv \trthr(t) = 0$ &
   \rga, \isn{rga.c3\_dec\_hd0} & \\
4 & $D, \Theta \vdash \Tr \cdot \trtP{q}{x}{r}$ &
   \rga, \isn{rga.c3\_core\_nonspine} & 2, guards\\
5 & $\neg D, \Theta \vdash t \NN,\ t' \NN,\ t < x,\ \trthr(t) = \mathrm{S}\,t'$,
   \ $t$ genuine & \rga, \isn{rga.c3\_spine\_facts} & guards\\
6 & $\neg D, \Theta \vdash \exists w.\ \Tr \cdot \trtP{1}{t'}{w}$ &
   \rga, \isn{rga.c3\_spine\_ex} & 2, 5\\
7 & $\Theta' \vdash \Tr \cdot u'$, \ $u' \equiv \trtP{1}{t'}{w}$ &
   ($\exists$E) opens 6; (hyp) & \\
8 & $\Theta' \vdash M[t]$ & (IH) at $t$ & 5\\
9 & $\Theta' \vdash \ri{\kc U}{u'}{\Tr \cdot \trtP{u'_1}{t}{u'_3}}$ &
   $\forall$E at $u'$; modus ponens three times & 8, 5\\
10 & $\Theta' \vdash \Tr \cdot \trtP{1}{t}{w}$ &
   (E) at the slot $u'$; \rga, \isn{rga.c3\_ih\_back} & 9, 7\\
11 & $\Theta' \vdash \trtDet[u']$ & \cref{lem:tr-K1}(1) & 7\\
12 & $\Theta' \vdash \Tr \cdot \trtP{q}{x}{r}$ &
   \rga, \isn{rga.c3\_core\_spine} & 2, 5, 10, 11\\
13 & $\Theta \vdash \Tr \cdot \trtP{q}{x}{r}$ &
   ($\exists$E) closes 12; ($\vee$E) & 3, 4, 12\\
14 & $G_3, G_2, G_1, \Delta \vdash \ri{\kc U}{u}{\Tr \cdot \trtP{q}{x}{r}}$ &
   (I) at the slot $u$ & $u \NN$, 13\\
15 & $\Delta \vdash M[x]$ & ($\to$I) three times; $\forall$I & 14\\
\bottomrule
\end{tabular}
\end{center}
Here $\Theta'$ is $w \NN,\ \Tr \cdot \trtP{1}{t'}{w},\ \neg D,\ \Theta$
for a fresh variable $w$.  The mathematical content is in lines~4
and~12.  In the case $D$ the function part $t$ has no head step, so
$x$ is itself a redex, and the truth of $x$ at the value of its
reduct is one fold of the truth term at the clause of that redex.  In
the case $\neg D$ the head step of $x$ is a head step inside the
function part $t$, a smaller code; the induction hypothesis at $t$
moves the head point of $t'$ back to $t$ (line~10), and \rga
reassembles the truth of the application from the head point of its
function part, with determinacy (line~11) to identify the head that
the truth of the reduct had used.  The three modus ponens steps of
line~9 use the guards of $M[t]$ at $u'$, which \rga derives from
line~5 (\isn{rga.c3\_ih\_guards}).  Line~14 is the one use of rule~(I),
and line~10 the one use of rule~(E).

Part~2: by part~1, $\Gamma \vdash M[c]$.  Instantiate $u$ with
$\trtP{0}{c'}{r}$; \rga derives the three guards from the premises
(\isn{rga.c3\_bwd\_parts}); three modus ponens steps give
$\ri{\kc U}{\trtP{0}{c'}{r}}{\,\cdot\,}$, rule~(E) at $\kc U$ with
the premise $\trtV{c'}{r}$ gives the consequent, and \rga rewrites
the consequent to $\trtV{c}{r}$ (\isn{rga.c3\_bwd\_back}).

\medskip
The theory also states K1 as closed sentences with a rule-implication
at $\kc U$, for instance
$\emptyset \vdash \forall j.\ \ri{\kc U}{j}{\trtDet[j]}$
(\isn{c3\_exG.c3\_kit\_det}, \isn{c3\_exG.c3\_kit\_hs}).  The fold
does not use these sentences.

\subsubsection{Node truth, the node table and the citation}
\label{app:tr-node}

A node $j$ is a coded pair of a hypothesis list $\trtctx(j)$ and a
conclusion $\trtconc(j)$.  Two formulas of \rga from the \iga
development restrict the coded substitutions over which node truth
quantifies.  The \emph{guard} $\trtGd{z}$ (\isn{rga.fkiGz}) says that
every entry of $z$ is a well-formed genuine code that is a variable
or closed.  The \emph{closing condition} $\trtCl{z}{B}$
(\isn{rga.AllClT}) says that $z$ assigns closed codes to all variables
below the bound $B$.  \rga derives both to be decided
(\isn{rga.fki\_Gz\_B}, \isn{rga.fk\_allCl\_B}).

\begin{defi}[Node truth and the node table; \isn{c3\_exG.c3NdB},
\isn{c3\_exG.c3NdG}, \isn{c3\_exG.c3AllT}]
\label{def:tr-nd}
\[
  \trtNd{j}{B} \;\equiv\; \forall z.\;
   \trtGd{z} \to \bigl(\trtCl{z}{B} \to
   \ri{\kc H}{z, \trtctx(j)}{\trtV{\trtsub{z}{\trtconc(j)}}{1}}\bigr),
\]
\[
  \trtTab{l} \;\equiv\; \forall y.\; y < \mathrm{len}(l) \to
     \trtNd{l_y}{\mathrm{S}\,l_y},
\]
where $l_y$ is the entry of the coded list $l$ at the position $y$.
\end{defi}

The three arrows are implications of \rga with decided antecedents.
The hypothesis truth is treated differently.  The hypothesis truth is
a statement about truth atoms, which the \iga development decides by
bivalence of the truth term; node truth here places the hypothesis
truth in the antecedent of the rule-implication at $\kc H$, whose
antecedent at the slots $z, \trtctx(j)$ is
$\trtHyp{z}{\trtctx(j)}$ by the antecedent equation.  The bound of a
node in the table is the successor of the node's own code.

\begin{lem}[Introduction and use of node truth;
\isn{c3\_exG.c3\_nd\_intro}, \isn{c3\_exG.c3\_nd\_use}]
\label{lem:tr-nd}
\vp{classical; admissible rules of the host}
Let $\Gamma$ be a context of well-formed terms of the extended
language and $j$, $B$ well-formed terms of \rga with $\Gamma \vdash j \NN$ and $\Gamma \vdash B \NN$.
\begin{enumerate}
\item Suppose that $\Theta \vdash \trtV{\trtsub{z}{\trtconc(j)}}{1}$
  for every extension $\Theta$ of $\Gamma$ and every $z$ with
  $\Theta \vdash z \NN$, $\Theta \vdash \trtGd{z}$,
  $\Theta \vdash \trtCl{z}{B}$ and
  $\Theta \vdash \trtHyp{z}{\trtctx(j)}$.  Then
  $\Gamma \vdash \trtNd{j}{B}$.
\item If $\Gamma \vdash \trtNd{j}{B}$, $\Gamma \vdash z \NN$,
  $\Gamma \vdash \trtGd{z}$, $\Gamma \vdash \trtCl{z}{B}$ and
  $\Gamma \vdash \trtHyp{z}{\trtctx(j)}$, then
  $\Gamma \vdash \trtV{\trtsub{z}{\trtconc(j)}}{1}$.
\end{enumerate}
\end{lem}

\paragraph{Proof.}
Part~1: universal introduction in extension form
(\cref{lem:tr-ind}(1)), two introductions of an implication with a
decided antecedent, and rule~(I) at $\kc H$ with the slots
$z, \trtctx(j)$.  The slot premises of rule~(I) are $z \NN$ and
$\trtctx(j) \NN$, and rule~(I) discharges the antecedent
$\trtHyp{z}{\trtctx(j)}$.  Part~2: universal elimination, two modus
ponens steps, and rule~(E) at $\kc H$.

\begin{lem}[The citation; \isn{c3\_exG.c3\_nd\_cite}]
\label{lem:tr-cite}
\vp{classical; an admissible rule of the host}
Let $\Gamma \vdash \trtTab{t}$ and let $\Gamma$ derive that $t$,
$m$, $z$ are numbers and that $m < \mathrm{len}(t)$.  Write $t_m$
for the node of $t$ at the position $m$, and suppose that $\Gamma$
derives $\trtctx(t_m) = H$, $\trtGd{z}$,
$\trtCl{z}{\mathrm{S}\,t_m}$ and $\trtHyp{z}{H}$.  Then
$\Gamma \vdash \trtV{\trtsub{z}{\trtconc(t_m)}}{1}$.
\end{lem}

\paragraph{Proof.}
The \rga fact \isn{rga.c3\_cite\_pre} rewrites the premises to the entry
of the list that the node table reads and moves the hypothesis truth
along the equation $\trtctx(t_m) = H$ (\isn{rga.HypT\_cong}).  The node
table at $m$ gives $\trtNd{t_m}{\mathrm{S}\,t_m}$
(\isn{c3\_exG.c3\_ndAll\_E}), \cref{lem:tr-nd}(2) gives the truth of
the conclusion, and the \rga fact \isn{rga.c3\_cite\_post} rewrites the
result.  The use of \cref{lem:tr-nd}(2) is a use of rule~(E) at
$\kc H$: every citation of an earlier node is one application of
rule~(E).

\subsubsection{The frame of an arm}
\label{app:tr-frame}

In the coded list the code $k$ of a list with a first node is a pair
of that node, written $k_1$, and of the list $k_2$ of the earlier
nodes; $\trtctx(k)$ and $\trtconc(k)$ abbreviate the hypothesis list
and the conclusion of $k_1$.  For a detector table $D$, the formula
$\trtOk{D}{x}$ of \rga says that $D$ accepts the list $x$
(\isn{rga.iTreeValidD}), and $\trtFire{d}{k}$ that the detector $d$
fires at the first node of $k$ (\isn{rga.ndFire}).

\begin{defi}[Arms; \isn{c3\_exG.c3Snd}, \isn{rga.c3SndR},
\isn{rga.c3CtF}]
\label{def:tr-arm}
The \emph{host arm} of a detector $d$ at a table $D$ is the
following statement of HOL: for every context $\Delta$ of well-formed
terms of the extended language and every well-formed term $k$ of
\rga, if $\Delta$ derives $k \NN$, $\trtFire{d}{k}$,
$\trtTab{k_2}$ and $\trtOk{D}{\mathrm{S}\,k}$, then
$\Delta \vdash \trtNd{k_1}{\mathrm{S}\,k_1}$.

The \emph{citation formula} is the formula of \rga
\[
  \trtCit{z}{k} \;\equiv\; \forall m.\; m < \mathrm{len}(k_2) \to
    \bigl(\trtctx((k_2)_m) = \trtctx(k) \to
      \trtV{\trtsub{z}{\trtconc((k_2)_m)}}{1}\bigr),
\]
which says that every earlier node with the hypothesis list of $k$
has a true conclusion under $z$.  The \emph{\rga arm} of $d$ at $D$
is the statement: for every context $\Delta$ of \rga and all $k$,
$z$, if $\Delta \rgad k \NN$, $\trtFire{d}{k}$,
$\trtOk{D}{\mathrm{S}\,k}$, $z \NN$, $\trtGd{z}$,
$\trtCl{z}{\mathrm{S}\,k}$, $\trtHyp{z}{\trtctx(k)}$ and
$\trtCit{z}{k}$, then
$\Delta \rgad \trtV{\trtsub{z}{\trtconc(k)}}{1}$.
\end{defi}

The \rga arm is the form in which the \iga development proves its
arms once the hypothesis truth is a context formula.  The citation
formula contains no rule-implication: under the hypothesis truth of
the node at hand, the truth of an earlier node with the same
hypothesis list is a plain truth atom.

\begin{lem}[The frame; \isn{c3\_exG.c3\_nd\_pad},
\isn{c3\_exG.c3\_arm\_frame}, \isn{c3\_exG.c3\_ct\_I},
\isn{c3\_exG.c3\_snd\_of\_R}]
\label{lem:tr-frame}
\vp{classical; parts~1 to~3 are admissible rules of the host}
Let $\Gamma$ be a context of well-formed terms of the extended
language.
\begin{enumerate}
\item (Padding.)  If $\Gamma$ derives $j \NN$, $K \NN$, $j < K$ and
  $\trtNd{j}{K}$, then $\Gamma \vdash \trtNd{j}{\mathrm{S}\,j}$.
\item (Frame.)  Let $\Gamma \vdash k \NN$.  Suppose that
  $\Theta \vdash \trtV{\trtsub{z}{\trtconc(k)}}{1}$ for every
  extension $\Theta$ of $\Gamma$ and every $z$ with
  $\Theta \vdash z \NN$, $\trtGd{z}$, $\trtCl{z}{\mathrm{S}\,k}$ and
  $\trtHyp{z}{\trtctx(k)}$.  Then
  $\Gamma \vdash \trtNd{k_1}{\mathrm{S}\,k_1}$.
\item (Citations.)  If $\Gamma$ derives $\trtTab{k_2}$, $k \NN$,
  $z \NN$, $\trtGd{z}$, $\trtCl{z}{\mathrm{S}\,k}$,
  $\trtHyp{z}{\trtctx(k)}$ and $\trtOk{D}{\mathrm{S}\,k}$, then
  $\Gamma \vdash \trtCit{z}{k}$.
\item If the \rga arm of $d$ at $D$ holds, then the host arm of $d$
  at $D$ holds.
\end{enumerate}
\end{lem}

\paragraph{Proof.}
Part~1 lowers the bound one step at a time
(\isn{c3\_exG.c3\_nd\_pad\_step}): a substitution that closes the
variables below $m$ is padded at the key $m$ to a substitution that
closes the variables below $\mathrm{S}\,m$, and the image of the
node, which contains no variable from $m$ on, does not change (the
\rga facts \isn{rga.c3\_padstep\_ex}, which exports the padded
substitution as an existential, and \isn{rga.c3\_pad\_back}).  The
iteration is the host's number induction on the distance $K - j$,
with node truth, a formula with a rule-implication, in the motive.
Part~2 is \cref{lem:tr-nd}(1) at the bound $\mathrm{S}\,k$ followed
by part~1.  Part~3 is a universal introduction and two introductions
of decided implications; the body is \cref{lem:tr-cite}, with the
closing condition at the cited node obtained from the closing
condition at $k$ (\isn{rga.c3\_allCl\_cited}).  Part~4: by part~2 the
goal is the truth of the conclusion at an extension
$\Theta$ under the four facts about $z$; part~3 gives
$\Theta \vdash \trtCit{z}{k}$, and \cref{lem:tr-via}(2) moves the
\rga arm, at the premise list of its eight hypotheses, to $\Theta$.
The proofs of parts~1 and~3 are given here from the statements of
their lemmas and the plan recorded in the theory text.

\subsubsection{The forty-two arms}
\label{app:tr-arms}

\iga's checker has forty-two detectors: the forty-one detectors of
\rga's list (\isn{rga.drvChkList}) and the detector of the fixed-point
rule (\isn{rga.chkGfixIdx}); the list of all of them is
\isn{rga.drvChkListI}, and $D_{\mathrm I}$ denotes the compiled table
(the term \isn{drvChkIdxG drvChkListI} of the context \isn{rga}).  Each arm is proved at an arbitrary
table $D$ under the one premise that accepted positions of $D$ have
well-formed genuine conclusions (\isn{rga.ndTblWG}), which the imported
fact \isn{rga.fcw\_tblWG\_IGA} supplies for $D_{\mathrm I}$.  The arms
fall into four groups by what the host contributes inside the arm.
The names are the names of the detectors' rules.

\begin{center}
\small
\begin{tabular}{@{}lp{0.24\linewidth}p{0.60\linewidth}@{}}
\toprule
group & host step inside the arm & arms\\
\midrule
A (25) & none & hyp, pr0, trueEqI, trueEqE, falseEqI, falseEqE,
  dnegI, dnegE, disjI1, disjI2, disjI3, disjE2, disjE3, eqRefl,
  eqSym, neSym, sucNe0, sucTI, sucTE, sucEqE, sucNeI, sucNeE, eqTI,
  eqTE, botTE\\
B (12) & one kit fact or one citation at another context &
  conv, convEq (K2); convE, convNegE (K1, head step); negE (K1,
  determinacy); allE, notAllI, eqSubs (K3); cut, wk1, disjE1, sub1
  (citation)\\
C (4) & a quantifier or an induction of the host &
  allI, notAllE, rSuc, natInd\\
D (1) & the host's fixed-point rule & gfix\\
\bottomrule
\end{tabular}
\end{center}
One arm of each of the groups A, B and C follows; the arm of group~D
has its own subsection.

\paragraph{Group A; representative: disjI1 (\isn{rga.c3R\_disjI1}).}
An arm of group~A is an \rga arm, proved in \rga by the text of the
corresponding arm of the \iga development with the hypothesis truth
and the citation formula as context formulas, and
\cref{lem:tr-frame}(4) makes the \rga arm a host arm.  The rule
disjI1 infers $a \vee b$ from $a$ at the same hypothesis list.  The
\rga arm at $k$, $z$:
\begin{enumerate}
\item The detector's elimination (\isn{rga.ndFire\_disjI1\_elim}) gives a
  position $m < \mathrm{len}(k_2)$ of an earlier node with the
  hypothesis list of $k$ such that $\trtconc(k)$ is the code of a
  disjunction whose first part is the conclusion $a$ of the node at
  $m$.  The one-premise frame of \rga (\isn{rga.c3\_cite1R}) packages
  this step for all arms with one cited premise at the same
  hypothesis list.
\item The citation formula at $m$ (\isn{rga.c3\_CtF\_E}) gives
  $\trtV{\trtsub{z}{a}}{1}$.
\item $\trtconc(k)$ equals the coded disjunction of $a$ and its
  second part $b$ (\isn{rga.iOprHd2\_or\_eta}), and the coded
  substitution commutes with the coded disjunction
  (\isn{rga.iSubM\_mkOrS}).
\item The truth clause of the disjunction (\isn{rga.fkx\_T\_orT1}, a
  fold of $\Tr$ at that clause, a derivation of \rga) gives the value
  $1$ at the disjunction of $\trtsub{z}{a}$ and $\trtsub{z}{b}$,
  and the value moves along the equation of step~3
  (\isn{rga.c3k\_nd\_concl}).
\end{enumerate}
The other twenty-four arms of group~A differ in the detector's
elimination, in the number of cited premises (none for hyp and pr0,
which use the padding frame \isn{rga.c3\_padR} alone, hyp reading its
conclusion from the hypothesis truth; one, through
\isn{rga.c3\_cite1R}, for most arms; two for disjI3 and eqTI, through
the general frame \isn{rga.c3\_genR}), and in the truth clauses that are folded or
unfolded.  Each truth clause is a derivation of \rga, because folding
and unfolding the fixed point $\Tr$ at a given clause is a head
conversion.  These arms are generated from the arms of the \iga
development by a script; the text transcribes the arm
disjI1 and gives the others by their statements.

\paragraph{Group B; representative: conv (\isn{rga.c3P\_conv},
\isn{c3\_exG.c3\_snd\_conv}).}
The rule conv infers $c$ from $c'$ when $c$ reduces to $c'$ by one
head step.  An arm of group~B is cut in two.  The \rga part derives,
under the hypotheses of an \rga arm, a formula $P(k, z)$ of \rga
that packages what the host step uses (\isn{rga.c3SndRP}); the host part
derives the truth of the conclusion from $P(k, z)$, and
\isn{c3\_exG.c3\_snd\_of\_RP} assembles the two parts by the frame
exactly as in \cref{lem:tr-frame}(4).  For conv, $P(k, z)$ is an
existential over the cited position (\isn{rga.c3PkCv}):
\begin{enumerate}
\item (\rga.)  The detector's elimination (\isn{rga.ndFire\_conv\_elim})
  gives a position $m$ with the hypothesis list of $k$ whose
  conclusion $c'_0$ is the head reduct of $c_0 = \trtconc(k)$.  The
  citation formula gives $\trtV{\trtsub{z}{c'_0}}{1}$.  The coded
  head reduction commutes with a guarded substitution
  (\isn{rga.headRed\_subM\_G}): $\trthr(\trtsub{z}{c_0}) =
  \mathrm{S}\,\trtsub{z}{c'_0}$.  The image $\trtsub{z}{c_0}$ is a
  genuine code (\isn{rga.iSubM\_isCode\_of\_sigWfGnChk}).  \rga exports
  these facts as $\exists m.\,P'(k, z, m)$.
\item (Host.)  \Cref{lem:tr-ind}(2) opens the existential at a fresh
  variable, \rga's elimination \isn{rga.c3PkCv\_E} returns the facts, and
  \cref{lem:tr-K2}(2) at $c = \trtsub{z}{c_0}$,
  $c' = \trtsub{z}{c'_0}$, $r = 1$ gives
  $\trtV{\trtsub{z}{\trtconc(k)}}{1}$.
\end{enumerate}
The other arms of group~B have the same two parts and differ in the
host step.  The arm convEq is conv at an equation, with K2 at the value of
one side.  The arms convE and convNegE are the converse rules and use the
forward head step, \cref{lem:tr-K1}(3), at the value $1$ and at the
value $0$.  The arm negE has cited premises $g$ and $\neg g$; the truth
clauses give the values $1$ and $0$ at the image of $g$, and
determinacy, \cref{lem:tr-K1}(2), gives $0 = 1$, from which \rga
derives the goal.  The arms allE and notAllI instantiate a universal at a
term $a$: the truth clause of the universal speaks of the body at
the numeral code of the value of $a$, and \cref{lem:tr-K3}(2) moves
between that numeral code and the code of $a$.  The arm eqSubs replaces
equals in a context term and uses \cref{lem:tr-K3}(1) at the
replaced variable (\isn{c3\_exG.c3\_sw\_step}).  The four arms cut,
wk1, disjE1 and sub1 cite a premise whose hypothesis list differs
from the hypothesis list of $k$ (an added hypothesis, or the list
under a substitution), so the citation formula does not cover the
premise: the \rga part derives the hypothesis truth at the cited
node's list, from the hypothesis truth at $k$ and the truth of the
added hypothesis, and the host part is \cref{lem:tr-cite}
(\isn{c3\_exG.c3\_snd\_ct}; for sub1 at a composed substitution,
\isn{c3\_exG.c3\_snd\_sub1}).  Of group~B the text transcribes the host part of
conv; the others are summaries, by their statements
and the one host step that each mechanized proof names, and are not
transcriptions of those proofs.

\paragraph{Group C; representative: allI
(\isn{rga.c3P\_allI}, \isn{c3\_exG.c3\_snd\_allI}).}
The rule allI infers $\forall x.\,b$ from a premise that derives $b$
at an eigenvariable, with the hypothesis that the eigenvariable is a
number added to the lifted hypothesis list.  The truth clause of a
universal at the value $1$ asks for the truth of the body at every
numeral code.
\begin{enumerate}
\item (\rga.)  The detector's elimination and bookkeeping about the
  cited node are exported as an existential over the cited position
  $m$ (\isn{rga.c3PkAI}).
\item (Host.)  After opening the existential, \cref{lem:tr-ind}(1)
  introduces a number $n$ at an extension.  Let $s$ be the
  substitution $z$ shifted by one key, with the numeral code of $n$
  at the key of the eigenvariable (\isn{rga.sigShiftExt}).  \rga derives
  the guard, the closing condition and the hypothesis truth of the
  cited node at $s$ (\isn{rga.c3\_cite\_facts}, \isn{rga.c3k\_nd\_hyp\_shift}): the lifted hypotheses are
  true under $s$ because they are the images of the hypotheses of
  $k$ under $z$, and the hypothesis that the eigenvariable is a
  number is true at a numeral code.
\item (Host.)  \Cref{lem:tr-cite} at $s$ gives the truth of the
  premise's conclusion under $s$, which \rga rewrites to the truth of
  the body of $\trtsub{z}{\trtconc(k)}$ at the numeral code of $n$
  (\isn{rga.c3\_allI\_post}).
\item (\rga.)  From the universal over $n$ of step~3, a formula of
  \rga, the truth clause of the universal gives the value $1$
  (\isn{rga.c3\_allT\_univ}).
\end{enumerate}
The citation of step~3 happens under the universal quantifier over
$n$; that the citation is available there, by rule~(E) at $\kc H$ at
any extension, is what the node table as a context formula with
rule-implications provides.  The arm notAllE is the dual arm with the same
shifted substitution.  The arm rSuc, the successor step of the recursor,
uses \cref{lem:tr-K3}(1) at the recursion variable.  The arm natInd, number
induction, proves a stage lemma (\isn{c3\_exG.c3\_natInd\_stage}) by
the host's number induction (\isn{kS.ir\_nat\_ind\_sig}) at a motive
that says that the conclusion of the step premise is true at the
numeral code of the induction variable; each step is one citation of
the step premise at an updated substitution, and
\cref{lem:tr-K3}(1) then moves from the numeral code of the value to
the induction term.  The text on group~C is a summary, by the
statements and the host steps that the mechanized proofs name, and
is not a transcription of those proofs.

\subsubsection{The arm of the fixed-point rule}
\label{app:tr-gfix}

The fixed-point rule of \iga infers $c[x]$ from $\fix\,\Phi \cdot x$,
$x \NN$ and a second premise, the closure of the motive $c$ under
the body $\Phi$.  The arm shows that the conclusion is true when the
premises are.  The idea is the idea of the rule itself, one level up:
the truth of $\fix\,\Phi$ at a numeral is, by the truth clauses, a
fixed point as well, and the host's own fixed-point rule at the truth
body transports the truth of $\fix\,\Phi \cdot \bar n$ to the truth
of the motive at $\bar n$.  The closure premise of that application
is a statement about the truth of arbitrary instances of the body,
and the arm states that premise with a rule-implication at $\kc U$.

Write $G$ for the code of the fixed point $\fix\,\Phi$ under $z$ and
$Q$ for the code of the motive, as an abstraction, under $z$; the
theory computes both from the node (\isn{rga.fcGC}, \isn{rga.fcQC}).  The
\emph{closure premise} is (\isn{c3\_exG.c3Clo})
\[
  \mathsf{Clo} \;\equiv\; \forall c.\;
    \ri{\kc U}{\trtP{0}{A_c}{1}}{\trtV{Q \cdot \bar c}{1}},
\]
where $A_c$ is the code of the instance of the body $\Phi$ with the
motive $Q$ for the fixed point and the numeral of $c$ for the
argument, and $Q \cdot \bar c$ is the coded application of $Q$ to
the numeral code of $c$.  In words: if the body instance at $c$ is
true, then the motive is true at $c$.

\begin{lem}[The closure premise; \isn{c3\_exG.c3\_arm\_clo},
\isn{c3\_exG.c3\_clo\_E}]
\label{lem:tr-clo}
\vp{classical; admissible rules of the host}
At a node $k$ at which the fixed-point detector fires, in a context
that derives the node table of $k_2$, the acceptance of
$\mathrm{S}\,k$, the data of the detector, and the guard, closing
condition and hypothesis truth of $z$ at $k$: the context derives
$\mathsf{Clo}$.  Conversely, from $\mathsf{Clo}$, $c \NN$ and
$\trtV{A_c}{1}$ a context derives $\trtV{Q \cdot \bar c}{1}$.
\end{lem}

\paragraph{Proof.}
Universal introduction at $c$, then rule~(I) at $\kc U$ at the slot
$u = \trtP{0}{A_c}{1}$; the slot premise is the \rga fact
\isn{rga.c3\_clo\_slot}, and the rule discharges $\Tr \cdot u$, which is
$\trtV{A_c}{1}$.  Under that hypothesis:
\begin{enumerate}
\item \rga derives (\isn{rga.c3\_clo\_pre}) that the substitution $z_c$,
  which is $z$ updated at the eigenvariable of the second premise
  with the numeral code of $c$, is a number, satisfies the guard and
  the closing condition at the cited node, and makes the hypothesis
  list of the second premise true.  That list is the list of $k$
  with two more hypotheses: the eigenvariable is a number, which is
  true at a numeral code, and the body instance, which is true by the
  discharged hypothesis.
\item \Cref{lem:tr-cite} cites the second premise at $z_c$: the
  conclusion of the second premise, the motive at the eigenvariable,
  is true under $z_c$.
\item \rga rewrites that conclusion (\isn{rga.c3\_clo\_post}): the
  image is the body $Y$ of the motive at the numeral code of $c$,
  the application $Q \cdot \bar c$ is a genuine code, and
  $\trthr(Q \cdot \bar c) = \mathrm{S}\,Y$.
\item The converse head step, \cref{lem:tr-K2}(2), gives
  $\trtV{Q \cdot \bar c}{1}$.
\end{enumerate}
The converse direction is universal elimination and rule~(E) at
$\kc U$.

\begin{lem}[The transport; \isn{c3\_exG.c3\_tr\_ind},
\isn{c3\_exG.c3\_T\_gen}]
\label{lem:tr-tgen}
\vp{classical; an admissible rule of the host}
Let the data of the arm satisfy the conditions that the \iga
development collects in its locale \isn{fcTp} (imported; twenty-one
conditions on $G$, $Q$, the body code and the hypothesis $H$ that
records the detector's data).  Let $\Gamma$ be a context of
well-formed terms of the extended language that derives $m \NN$, $H$,
$\mathsf{Clo}$ and $\trtV{G \cdot \bar m}{1}$.  Then
$\Gamma \vdash \trtV{Q \cdot \bar m}{1}$.
\end{lem}

\paragraph{Proof.}
The proof is one application of the host's fixed-point rule at
\iga's truth body (\isn{c3\_exG.c3\_tr\_ind}, from
\isn{sgf\_hostG.sgv\_ir\_gfix\_par}): the motive is a formula of \rga, and the
closure of the motive under the truth body is derived at host
contexts, which may contain the rule-implication $\mathsf{Clo}$.
That last point is the difference from K1 and K3, whose closures are
derivations of \rga.  The motive is the gated motive of the \iga
development (\isn{rga.fcTM}): a conjunction of the truth atom, the
determinacy motive, and a \emph{goal conjunct} (\isn{rga.fcGAP}) which
says, for every $c$: if the point at hand is the value point of
$G \cdot \bar c$ at the value $1$, then $\trtV{Q \cdot \bar c}{1}$.
The closure has two parts.
\begin{enumerate}
\item The goal conjunct is introduced in the host
  (\isn{c3\_exG.c3\_GAP\_I}): universal introduction at $c$ and five
  case distinctions on formulas that \rga derives to be decided
  (the flag of the point, its value, its code, and two guard tests;
  \isn{c3\_exG.c3\_dsplit}).  In the one live case the point is the
  value point of $G \cdot \bar c$; the \rga fact
  \isn{fcTp.c3\_goal\_pre}, through the inversion of the truth body
  at an application of a fixed point (\isn{rga.fc\_inv\_beta}), shows
  that the body instance $A_c$ is true, with the induction hypothesis
  supplying the motive at the recursive occurrences; and
  \cref{lem:tr-clo} gives $\trtV{Q \cdot \bar c}{1}$.
\item With the goal conjunct as a premise, the rest of the closure is
  the closure of the \iga development (\isn{fcTp.c3\_closure\_gl},
  from the imported closures \isn{rga.fk\_tr\_closure} and
  \isn{rga.fk\_det\_closure} and the imported cases of the transport), a
  derivation of \rga moved by \cref{lem:tr-via}(2).
\end{enumerate}
The induction gives the motive at the point
$\trtP{0}{G \cdot \bar m}{1}$, and its goal conjunct at $c = m$ is
the claim.

\paragraph{The arm (\isn{c3\_exG.c3\_gfix\_arm},
\isn{c3\_exG.c3\_snd\_gfix}).}
\vp{classical; an admissible rule of the host}
By the frame, \cref{lem:tr-frame}(2), fix an extension with the four
facts about $z$, and derive the citation formula by
\cref{lem:tr-frame}(3).
\begin{enumerate}
\item \rga exports the detector's data as an existential over a
  packed witness (\isn{rga.c3\_arm\_ex\_R}; the data are the conjunction
  \isn{rga.fcDat} of twenty-five facts about the two cited positions,
  the eigenvariable $n_i$ and the value $n$ of the argument $x$
  under $z$).  \Cref{lem:tr-ind}(2) opens the existential.
\item The imported fact \isn{rga.fc\_arm\_fcTp} gives the conditions of
  \cref{lem:tr-tgen} for the data, and \cref{lem:tr-clo} gives
  $\mathsf{Clo}$.
\item The first premise, cited through the citation formula, gives
  the truth of the code of $\fix\,\Phi \cdot x$ under $z$.
  \Cref{lem:tr-K3}(2) moves from the code of $x$ under $z$ to the
  numeral code of its value $n$: $\trtV{G \cdot \bar n}{1}$
  (\isn{c3\_exG.c3\_arm\_tg}, between the \rga facts
  \isn{rga.c3\_tg\_pre} and \isn{rga.c3\_tg\_post}).
\item \Cref{lem:tr-tgen} gives $\trtV{Q \cdot \bar n}{1}$.
\item \Cref{lem:tr-K3}(2) moves back from the numeral code of $n$ to
  the code of $x$; \rga derives that the application of $Q$ to that
  code reduces by one head step to the image of the conclusion
  $c[x]$; the forward head step, \cref{lem:tr-K1}(3), gives the
  truth of the conclusion (\isn{c3\_exG.c3\_arm\_post}, between the
  \rga facts \isn{rga.c3\_post\_pre}, \isn{rga.c3\_post\_mid} and
  \isn{rga.c3\_post\_fin}).
\end{enumerate}
The arm uses rules (I) and (E) at $\kc U$ for the closure premise
and inside K2, rule~(E) at $\kc H$ in the citation of the second
premise, and the host's fixed-point rule at \iga's truth body.  In
\iga with bivalence of the truth term, the closure premise is an
implication whose antecedent, a truth atom, is decided by bivalence.

\subsubsection{The fold and the root}
\label{app:tr-fold}

\begin{lem}[The table of arms; \isn{c3\_exG.c3\_nest},
\isn{c3\_exG.c3\_snd\_table}]
\label{lem:tr-arms}
\vp{classical}
The host arm of the table $D_{\mathrm I}$ at $D_{\mathrm I}$ holds:
the statement of \cref{def:tr-arm} with $D_{\mathrm I}$ in the place
of the detector.
\end{lem}

\paragraph{Proof.}
The compiled table is the nested disjunction of its detectors
(\isn{rga.orNestIdx}).  \rga derives that if the nested table fires then its
first detector or the rest fires (\isn{rga.fc\_nest\_split}), and that the
empty nesting never fires; if the table fires at a node, a
disjunction elimination in the host at each layer
(\isn{c3\_exG.c3\_nest}, by induction on the list of detectors)
selects a detector that fires, and the forty-two arms of \S\ref{app:tr-arms} and
\S\ref{app:tr-gfix} (\isn{c3\_exG.c3\_arms}) apply.

\medskip
\noindent\textbf{The fold} (\isn{c3\_exG.c3\_fold}).
\vp{classical; an admissible rule of the host}
\emph{Let the host arm of $D$ at $D$ hold, let $\Gamma$ be a context
of well-formed terms of the extended language and
$\Gamma \trtR x \NN$.  Then
$\Gamma \vdash \trtOk{D}{x} \to \trtTab{x}$.}

\paragraph{Proof.}
Course-of-values induction, \cref{lem:tr-ind}(3), at the motive
$\trtOk{D}{x} \to \trtTab{x}$, which contains the rule-implications
of the node table.  In the step at $x$ and $\Delta$, with (IH) the
induction hypothesis and $k$ the predecessor of $x$:
\begin{center}
\small
\begin{tabular}{@{}rlll@{}}
\toprule
 & judgment & rule & from\\
\midrule
1 & $\Delta \vdash \trtOk{D}{x} \BB$ & \rga, \isn{rga.fc\_acc\_B} & \\
2 & $\Delta_1 \vdash x = 0 \vee x = \mathrm{S}\,k$, \
    $\Delta_1 \equiv \trtOk{D}{x}, \Delta$ & \rga & \\
3 & $x = 0, \Delta_1 \vdash \trtTab{x}$ &
   empty table, \isn{c3\_exG.c3\_all\_nil} & \\
4 & $\Delta_2 \vdash \trtFire{D}{k},\ \trtOk{D}{\mathrm{S}\,k},\
    \trtOk{D}{k_2},\ k_2 < x,\ \mathrm{cons}(k_1, k_2) = x$ &
   \rga, \isn{rga.c3\_fold\_split} & \\
5 & $\Delta_2 \vdash \trtOk{D}{k_2} \to \trtTab{k_2}$ &
   (IH) at $k_2$ & 4\\
6 & $\Delta_2 \vdash \trtTab{k_2}$ & modus ponens & 5, 4\\
7 & $\Delta_2 \vdash \trtNd{k_1}{\mathrm{S}\,k_1}$ &
   host arm of $D$ at $D$ & 4, 6\\
8 & $\Delta_2 \vdash \trtTab{\mathrm{cons}(k_1, k_2)}$ &
   \isn{c3\_exG.c3\_all\_cons} & 7, 6\\
9 & $\Delta_2 \vdash \trtTab{x}$ & equation of line~4 & 8\\
10 & $\Delta_1 \vdash \trtTab{x}$ & ($\vee$E) & 2, 3, 9\\
11 & $\Delta \vdash \trtOk{D}{x} \to \trtTab{x}$ & ($\to$I) & 1, 10\\
\bottomrule
\end{tabular}
\end{center}
Here $\Delta_2$ is $x = \mathrm{S}\,k,\ \Delta_1$.  Line~4 is the
unfolding of acceptance at a nonempty list: the table fires at the
first node, and the list of the earlier nodes is accepted and has a
smaller code.  The empty node table of line~3 holds because no
position lies below the length $0$ (\isn{rga.c3\_nil\_contra}); the node
table of a list with a first node, line~8, is a case distinction on
the position (\isn{rga.c3\_cons\_cases}).

\medskip
\noindent\textbf{The root} (\isn{c3\_exG.c3\_root\_step},
\isn{c3\_exG.c3\_nd\_root}).
\vp{classical; an admissible rule of the host}
\emph{Let $\Gamma \vdash j \NN$ and let $\Gamma$ derive that the
hypothesis list of the node $j$ is empty, that its conclusion is
closed, and $\trtNd{j}{\mathrm{S}\,j}$.  Then
$\Gamma \vdash \trtV{\trtsub{0}{\trtconc(j)}}{1}$, where $0$ is the
code of the empty substitution.}

\paragraph{Proof.}
The empty substitution closes no variable, so node truth is used at
the bound $0$.  A node without hypotheses and with a closed
conclusion allows the bound to be lowered by one
(\isn{c3\_exG.c3\_root\_step}; the \rga fact \isn{rga.c3\_rootstep\_ex} exports
the substitution padded at one key, as in \cref{lem:tr-frame}(1)),
and a number induction of the host with node truth in the motive
lowers the bound from $\mathrm{S}\,j$ to $0$ (with the decided case
distinction of \isn{rga.c3\_root\_dec}).  \rga derives the guard of the
empty substitution, the closing condition at the bound $0$ and the
hypothesis truth at the empty list (\isn{rga.c3\_root\_zero}), and
\cref{lem:tr-nd}(2), a use of rule~(E) at $\kc H$, gives the claim.
The proof of this statement is given from the statements of the
lemmas named and the theory's description.

\medskip
\noindent\textbf{\Cref{thm:conIGA}, part~1}
(\isn{c3\_exG.c3\_ConIGA\_of\_fold}, \isn{c3\_exG.c3\_ConIGA},
\isn{c3\_ex.c3\_ConIGA}, \isn{rga.c3\_T\_ConIGA}).
\vp{derived, in the host at $\Ttr$}
\emph{$\emptyset \hst{\Ttr} \ConIGA$, where
$\ConIGA \equiv \forall p.\ \neg\,\mathrm{Chk}_{\mathrm{IGA}}(p,
\lceil 0 = 1\rceil)$ and $\mathrm{Chk}_{\mathrm{IGA}}$ is \iga's
compiled checker (\isn{rga.iChkI}).  More generally, every host of the
locale \isn{c3\_exG} derives $\ConIGA$ from no hypothesis.}

\paragraph{Proof.}
By \cref{lem:tr-ind}(1) let $p$ be a number at a context $\Delta$,
and write $I$ for $\mathrm{Chk}_{\mathrm{IGA}}(p, \lceil 0 = 1\rceil)$.
\begin{center}
\small
\begin{tabular}{@{}rlll@{}}
\toprule
 & judgment & rule & from\\
\midrule
1 & $\Delta \vdash I \BB$ & \rga, \isn{rga.c3\_hq\_iChkD} & \\
2 & $I, \Delta \vdash \trtOk{D_{\mathrm I}}{p}$, \ $0 < \mathrm{len}(p)$,
    \ $p_0 = j$ & \rga, \isn{rga.c3\_root\_pre} & \\
3 & $I, \Delta \vdash$ ``$\trtctx(j)$ is empty'',
    ``$\trtconc(j)$ is closed'',
    $\trtsub{0}{\trtconc(j)} = \lceil 0 = 1\rceil$ &
   \rga, \isn{rga.c3\_root\_pre} & \\
4 & $I, \Delta \vdash \trtOk{D_{\mathrm I}}{p} \to \trtTab{p}$ &
   the fold, with \cref{lem:tr-arms} & \\
5 & $I, \Delta \vdash \trtTab{p}$ & modus ponens & 4, 2\\
6 & $I, \Delta \vdash \trtNd{j}{\mathrm{S}\,j}$ &
   node table at the position $0$ & 5, 2\\
7 & $I, \Delta \vdash \trtV{\trtsub{0}{\trtconc(j)}}{1}$ &
   the root & 6, 3\\
8 & $I, \Delta \vdash \neg I$ & \rga, \isn{rga.c3\_root\_post} & 3, 7\\
9 & $\neg I, \Delta \vdash \neg I$ & (hyp) & \\
10 & $\Delta \vdash \neg I$ & ($\vee$E) on $I \BB$ & 1, 8, 9\\
\bottomrule
\end{tabular}
\end{center}
In line~2, $j$ is the first node of the accepted list, which the
checker tests to have no hypotheses and the conclusion
$\lceil 0 = 1\rceil$.  Line~8: from the truth of the code of
$0 = 1$, \rga derives every well-formed formula
(\isn{rga.c3\_root\_post}: \rga refutes the truth of the code of
$0 = 1$, \isn{rga.tr\_bot\_refuted}, imported);
here the formula derived is $\neg I$.  Line~10 is the case distinction on the
decided formula $I$.  The statement at $\Ttr$ is the instance at the
host of \cref{lem:tr-tab} (\isn{rga.c3\_T}).

\medskip
\noindent\textbf{\Cref{thm:conIGA}, part~2, and the separation}
(\isn{rga.gi\_goedel2\_ConIGA}, \isn{rga.sgv\_iga\_incl\_tab},
\isn{rga.c3\_separation}).
\vp{classical}
\emph{$\emptyset \nigad \ConIGA$; and $\Gamma \igad c$ implies
$\Gamma \hst{\Ttr} c$ for all $\Gamma$ and $c$.}

\paragraph{Proof.}
The first statement is second incompleteness for \iga, an imported
theorem (\isn{rga.gi\_goedel2\_ConIGA}, session \isn{IGA\_Goedel}); its
proof is not transcribed.  The second is \cref{lem:tr-entR} at the
table (\isn{rga.sgv\_iga\_incl\_tab}).  The theorem \isn{rga.c3\_separation}
is the conjunction of part~1 and these two statements.

\begin{cor}[\iga's consistency through the host;
\isn{rga.c3\_IGA\_consistent\_via\_ConIGA}]
\label{cor:tr-coniga}
\vp{classical}
\iga does not derive $0 = 1$ from no hypothesis.
\end{cor}

\paragraph{Proof.}
Suppose $P$ is a proof of $0 = 1$ from no hypothesis in \iga.  By the
faithfulness of \iga's checker (\isn{rga.iChkI\_faithful}, imported),
\rga derives $\mathrm{Chk}_{\mathrm{IGA}}(\lceil P\rceil, \lceil 0 =
1\rceil)$; the instance of $\ConIGA$ at the code of $P$ is the
negation of that formula, so $\ConIGA \rgad 0 = 1$
(\isn{rga.c3\_inst\_ConIGA}).  The judgment is a judgment of \iga and of
the host at $\Ttr$ by \cref{lem:tr-entR}, and a cut against part~1 of
\cref{thm:conIGA} (\cref{lem:tr-via}(1)) gives
$\emptyset \hst{\Ttr} 0 = 1$, which contradicts \cref{lem:tr-tab}.
The proof uses the soundness of the host and no soundness fact of
\iga.

\paragraph{Where the host's rules enter.}
The following list collects the uses, from the proofs above.
\begin{itemize}
\item Rules (I) and (E) at $\kc H$: in node truth
  (\cref{lem:tr-nd}), hence once in the frame of every arm and once
  in every citation.
\item Rules (I) and (E) at $\kc U$: in the converse head step
  (\cref{lem:tr-K2}; used by the arms conv and convEq and by the
  fixed-point arm) and in the closure premise of the fixed-point arm
  (\cref{lem:tr-clo}).
\item The fixed-point rule of the host, at \iga's truth body and at
  a motive of \rga, with a closure derived at contexts with
  rule-implications: in the transport (\cref{lem:tr-tgen}).
\item Induction of the host at motives with rule-implications: the
  course-of-values induction of the fold and of
  \cref{lem:tr-K2}, and the number inductions of the padding, of
  the root and of the arm natInd.
\end{itemize}
Twenty-five of the forty-two arms use no rule of the host inside the
arm.  A dependency check that the build enforces
(\isn{SGR\_Check}, \isn{SGR\_Final}) records that the proof of
part~1 depends on no oracle, on no bivalence rule or lemma derived
from one, and on no soundness, consistency or incompleteness fact,
and that the proof of \cref{cor:tr-coniga} depends on no soundness
fact of \iga.

\subsubsection{The reflection sentence}
\label{app:tr-rfn}

This subsection proves \cref{prop:rfn}.  The sentence is
\[
  \mathit{Rfn}_{\mathrm{IGA}} \;\equiv\; \forall p.\,\forall c.\
    \mathrm{Chk}_{\mathrm{IGA}}(p, c) \to
    \bigl(\mathrm{cl}(c) \to \trtV{c}{1}\bigr)
\]
(\isn{rga.c3Rfn\_def}, with the matrix \isn{rga.c3RfnI\_def}).  Here
$\mathrm{Chk}_{\mathrm{IGA}}(p, c)$ is \iga's compiled checker
(\isn{rga.iChkI}), the checker of $\ConIGA$.  By its definition
(\isn{rga.iChkD\_def}, at \iga's detector table) the formula is a
conjunction of four tests: the list $p$ is accepted by the table,
$p$ is not $0$, the hypothesis list of the first node of $p$ is
empty, and the conclusion of that node is $c$.  The test
$\mathrm{cl}(c)$ is the formula ``the closedness scan of $c$ is not
$0$'', and $\trtV{c}{1}$ is the truth term at the value
point of $c$ and $1$, in the notation of \S\ref{app:tr-conIGA}.  The
sentence is closed and well-formed in \rga's language.  It has one guard besides acceptance, the
closedness of $c$; well-formedness of an accepted conclusion and its
being the code of a term are not guards, because they follow from
acceptance (see line~3 below).

\medskip
\noindent\textbf{\Cref{prop:rfn}, part~1}
(\isn{c3\_exG.c3\_Rfn}, \isn{rga.c3\_T\_Rfn}).
\vp{derived, in the host at $\Ttr$}
\emph{$\emptyset \hst{\Ttr} \mathit{Rfn}_{\mathrm{IGA}}$; more
generally, every host of the locale \isn{c3\_exG} derives the
sentence from no hypothesis.}

\paragraph{Proof.}
By \cref{lem:tr-ind}(1), applied twice, let $p$ and $c$ be numbers
at a context $\Delta$.  Write $I$ for
$\mathrm{Chk}_{\mathrm{IGA}}(p, c)$ and $g$ for $\mathrm{cl}(c)$.
Both are decided at $\Delta$ (\isn{rga.c3\_hq\_iChkD} for $I$; $g$
is the negation of an equation between numbers), so each implication
is introduced from a derivation under its antecedent as a hypothesis
(\isn{kS.ir\_impI\_bool}).  Let $\Delta'$ be $g, I, \Delta$.
\begin{center}
\small
\begin{tabular}{@{}rlll@{}}
\toprule
 & judgment & rule & from\\
\midrule
1 & $\Delta' \vdash \trtOk{D_{\mathrm I}}{p}$, \ $0 < \mathrm{len}(p)$,
    \ $p_0 = j$ & \rga, \isn{rga.c3\_root\_preG} & \\
2 & $\Delta' \vdash$ ``$\trtctx(j)$ is empty'',
    ``$\trtconc(j)$ is closed'' & \rga, \isn{rga.c3\_root\_preG} & \\
3 & $\Delta' \vdash \trtsub{0}{\trtconc(j)} = c$ &
   \rga, \isn{rga.c3\_root\_preG} & \\
4 & $\Delta' \vdash \trtOk{D_{\mathrm I}}{p} \to \trtTab{p}$ &
   the fold, with \cref{lem:tr-arms} & \\
5 & $\Delta' \vdash \trtTab{p}$ & modus ponens & 4, 1\\
6 & $\Delta' \vdash \trtNd{j}{\mathrm{S}\,j}$ &
   node table at the position $0$ & 5, 1\\
7 & $\Delta' \vdash \trtV{\trtsub{0}{\trtconc(j)}}{1}$ &
   the root & 6, 2\\
8 & $\Delta' \vdash \trtV{c}{1}$ & \rga, replacement of equals & 3, 7\\
\bottomrule
\end{tabular}
\end{center}
Lines~1 to~3 are the counterpart, at an open conclusion $c$, of
lines~2 and~3 of the proof of \cref{thm:conIGA}, part~1; they are
derivations of \rga from $p\NN$, $c\NN$, $I$ and $g$.  In line~2 the
closedness of the node's conclusion comes from $g$ and the
checker's test that the conclusion is $c$.  Line~3 uses the
invariant of \iga's detector table (\isn{rga.fcw\_tblWG\_IGA}): at
every accepted nonempty list, the conclusion of the first node
passes the well-formedness test and the test for codes of terms.
For a code that passes both tests the empty substitution is the
identity, which gives the equation.  Lines~4 to~7 are lines~4 to~7 of
that proof, the fold and the root unchanged.  The statement at
$\Ttr$ is the instance at the host of \cref{lem:tr-tab}.

\medskip
\noindent\textbf{\Cref{prop:rfn}, part~2}
(\isn{rga.c3\_ConIGA\_of\_Rfn}).
\vp{derived, in \rga}
\emph{$\mathit{Rfn}_{\mathrm{IGA}} \rgad \ConIGA$.}

\paragraph{Proof.}
Let $x$ be a fresh variable with $x\NN$; the goal is
$\neg\,\mathrm{Chk}_{\mathrm{IGA}}(x, \lceil 0 = 1\rceil)$.  The
hypothesis, instantiated at $x$ and at the numeral
$\lceil 0 = 1\rceil$, is
$I \to (\mathrm{cl}(\lceil 0 = 1\rceil) \to
\trtV{\lceil 0 = 1\rceil}{1})$ with
$I \equiv \mathrm{Chk}_{\mathrm{IGA}}(x, \lceil 0 = 1\rceil)$.  The
formula $I$ is decided.  Under the hypothesis $I$, two steps of modus
ponens, the second with the closedness of the code of $0 = 1$, a
fact of \rga about one numeral, give
$\trtV{\lceil 0 = 1\rceil}{1}$; and from the truth of the code of
$0 = 1$ \rga derives every well-formed formula
(\isn{rga.c3\_root\_post}, as in line~8 of the proof of
\cref{thm:conIGA}, part~1), here $\neg I$.  Under the hypothesis
$\neg I$ the goal is the hypothesis.  The derivation uses no rule of
a host.

\medskip
\noindent\textbf{\Cref{prop:rfn}, part~3, and the separation}
(\isn{rga.c3\_Rfn\_not\_iga}, \isn{rga.c3\_Rfn\_sep}).
\vp{classical}
\emph{$\emptyset \nigad \mathit{Rfn}_{\mathrm{IGA}}$.}

\paragraph{Proof.}
Suppose $\emptyset \igad \mathit{Rfn}_{\mathrm{IGA}}$.  The judgment
of part~2 is a judgment of \iga, and a cut in \iga gives
$\emptyset \igad \ConIGA$, which contradicts second incompleteness
for \iga (\isn{rga.gi\_goedel2\_ConIGA}, imported).  The fact
\isn{rga.c3\_Rfn\_sep} is the conjunction of part~1 at $\Ttr$ and
this statement.

\medskip
A dependency check that the build enforces (\isn{SGR\_RfnCheck})
records, in the manner of the check for \cref{thm:conIGA}: that no
result of this subsection depends on an oracle; that the proof of
part~1 depends on no bivalence rule or lemma derived from one and on
no soundness, consistency or incompleteness fact; that the proof of
part~2 depends on no rule of a host and on none of those facts; and
that the proof of part~3 depends on second incompleteness for \iga
and on part~2, and not on part~1.

\subsubsection{The same fold at other tables}
\label{app:tr-generic}

The proof above is written for the truth term of \iga.  For the
family of tables of \S\ref{sec:family} the development proves the
fold a second time, for the truth term of the language of an
arbitrary finite table, from a list of assumptions about that truth
term.  \S\ref{app:fam-kit} states the kit and the fold in that form
and proves that the family provides the data.  This paragraph states the list as far as the comparison with
the proof above goes; the facts are cited by their statements, and
their proofs are not transcribed here.

The locale \isn{c3x\_fk0} fixes a host, a list of clause
specifications that generates a truth body (\iga's clauses followed
by generated clauses for the rule-implications of the specified
constants), with truth term $\mathrm{Tt}$, and two further constants:
$\kc H$ with the antecedent equation
$\ante(\kc H, z, h) = \mathsf{Hyp}_{\mathrm{Tt}}(z, h)$, and a truth
constant $\kc T$ given by two rule-shaped laws, from $\mathrm{Tt}
\cdot d$ together with a supplied side fact $s_T(d)$ to the antecedent
of $\kc T$ at $d$, and back (both constants take fixed closed prefix
arguments before $z, h$ and $d$).  The locale
\isn{c3x\_fkU} states thirty-eight assumptions, each obtained from
an assumption of the truth kit of the \iga development by replacing
\iga's entailment with the host's and \iga's truth term with
$\mathrm{Tt}$: the laws of the guard, the truth clauses in both
directions, determinacy, the two head steps and the congruence.  The
\iga development has forty-three such assumptions; five have no
counterpart or are theorems.  The theorem
\isn{c3x\_fkU\_of\_fk0}, a top-level fact, derives the thirty-eight from
\isn{c3x\_fk0}.

Two differences from the proof above matter for a reader who
compares the two.  First, in the generic kit the converse head step
(\isn{c3x\_trcG.c3x\_H\_bwd}) is proved by one ground induction on
the truth of the reduct point, at a motive with implications of \rga
and no rule-implication; the rule-implication at $\kc U$ of
\cref{lem:tr-K2} is specific to the proof at $\Ttr$.  Second, in the
generic fold the rule-implications enter at $\kc H$, in node truth,
and at $\kc T$, in the closure premise of the fixed-point arm.

\subsubsection{What is not shown}

\Cref{thm:conIGA} is about one sentence, the consistency sentence of
\iga's compiled checker; its reading as ``\iga does not derive
$0 = 1$'' is classical, through the faithfulness of that checker.
The proof does not show that a rule-implication is the only device
with which a system over \iga derives $\ConIGA$; the body names
other such systems.  In the host's derivations the truth term is
truth for \iga's language, not derivability.  This subsection does not transcribe the proofs
of the imported facts: the truth clauses and their closures, the
ground induction for $\Tr$, the congruence theorem, the detectors'
eliminations, the conditions of the transport, the table invariant,
the faithfulness of \iga's checker and second incompleteness for
\iga.  Of the forty-two arms, the text gives one representative of
each group and describes the others by their differences; a reader
who wants to check a particular arm will find its \rga part under
the name \isn{c3R\_}\emph{rule} or \isn{c3P\_}\emph{rule} and its
host part under \isn{c3\_exG.c3\_snd\_}\emph{rule}.

\subsection{The checker of a host is faithful}
\label{app:tr-faithful}

Let $T = (E, \ar, \lv, \ante)$ be a table with primitive recursive
coders (the locale \isn{sri\_tab\_re} of \S\ref{sec:pg}).  The
checker of the host at $T$ is compiled from a detector list
(\isn{rga.hostL}): \rga's forty-one detectors; detectors for rules (I)
and (E); detectors for the rules that the host reads over the
extended language; and a detector for the fixed-point rule with its
grammar (\isn{rga.chkGfixHIdx}).  The detectors read the table through
three primitive recursive indices: $\mathit{Mi}$ for membership in
$E$, $\mathit{Ar}$ for the arity, and $\mathit{Tm}$ for the
\emph{coded antecedent template}, the code of the antecedent at
variables in the slots.

\begin{defi}[The index interface; locale \isn{c3x\_ix}]
\label{def:tr-ix}
The indices $\mathit{Mi}$, $\mathit{Ar}$, $\mathit{Tm}$ satisfy the
\emph{index interface} of $T$ when, for the functions that the
indices compute at the first argument $0$:
$\mathit{Mi}(k) \neq 0$ exactly when $\kc k \in E$; and for
$\kc k \in E$, $\mathit{Ar}(k) = \ar(\kc k)$ and
$\mathit{Tm}(k) = \lceil \ante(\kc k, v_0, \dots,
v_{\ar(\kc k) - 1})\rceil$.
\end{defi}

Write $\mathrm{Chk}_T$ for the compiled checker at given indices
(\isn{rga.iChkD} at the compiled list) and $D_T$ for the compiled
table.

\medskip
\noindent\textbf{\Cref{lem:faithful}}
(\isn{sri\_tab\_re.c3x\_hostLg\_faithful},
\isn{sri\_tab\_re.c3x\_hostLg\_faithful\_fin}).
\vp{classical; derivations in RGA}
\emph{Let the indices satisfy the index interface of $T$.  Then for
every proof list $P$ and every term $c$,
\[
  \emptyset \rgad \mathrm{Chk}_T(\lceil P\rceil, \lceil c\rceil)
  \quad\text{iff}\quad
  \text{$P$ is a proof of $c$ from no hypothesis in the host at $T$.}
\]
If the set of constants of $T$ is the set of a finite list
$\mathit{ks}$, then the indices \isn{rga.finMemIdx}~$\mathit{ks}$,
\isn{rga.finTabIdx}~$\mathit{ks}$~$\ar$ and
\isn{rga.finTabIdx}~$\mathit{ks}$ at the coded templates satisfy the
index interface, and the equivalence holds for the checker at these
indices.}

\paragraph{Proof.}
The proof has three steps; the first is the content.
\begin{enumerate}
\item (The table fires exactly at the steps of the host;
  \isn{sri\_tab\_re.c3x\_hostLg\_fires\_iff}.)  For all $P$,
  $\Gamma$, $c$: the function that $D_T$ computes is nonzero at the
  codes of $(P, \Gamma)$ and $c$ exactly when the judgment
  $\Gamma \vdash c$ follows by one step of the host from judgments of
  the list $P$.  The table is a nested disjunction, so the claim is
  one such equivalence for each detector.  For \rga's detectors the
  equivalences are imported.  For the detectors of (I) and (E), the detector decodes the
  rule-implication, tests membership and arity through
  $\mathit{Mi}$ and $\mathit{Ar}$, computes the antecedent as the
  coded substitution instance of the template $\mathit{Tm}(k)$ at
  the coded slots, and compares; the index interface turns these
  tests into the side conditions of the rules, and the coded
  substitution instance into the code of $\ante(\kc k, \vec t\,)$,
  because the antecedent commutes with substitution.  For the detectors of the rules read over the extended language (twins of \rga's detectors that test the extended language through $\mathit{Mi}$) and the fixed-point detector, the
  equivalence is \isn{sri\_tab\_re.c3x\_hostLg\_LX} with
  \isn{c3x\_ix.c3x\_gfixH\_GX}: the fixed-point detector fires
  exactly at the fixed-point rule with the grammar, where the
  positivity test and the test for the extended language are
  primitive recursive given $\mathit{Mi}$ and $\mathit{Ar}$.
\item (From the table to the checker.)  The compiled checker runs
  the table along the coded list.  By induction on the list, the
  function that the checker computes is nonzero at
  $\lceil P\rceil, \lceil c\rceil$ exactly when $P$ is a proof of
  $c$ from no hypothesis.
\item (From the computed function to derivability in \rga.)  The
  checker is the application of a compiled primitive recursive index
  to numerals.  \rga derives the value of every such application,
  and \rga is consistent, so \rga derives
  $\mathrm{Chk}_T(\lceil P\rceil, \lceil c\rceil)$ exactly when the
  computed value is nonzero.
\end{enumerate}
Steps~2 and~3 are the generic part that the development proves once
for every detector table (\isn{sri\_tab\_re.c3x\_hostLx\_faithful}).
For a finite list the index interface is
\isn{sri\_tab.c3x\_ix\_fin}: the three indices are finite case
distinctions over the list.

\subsubsection{What is not shown}

The text of this proof is a summary by the statements of the facts
named; the proofs of the individual detectors' equivalences are not
transcribed.  The
equivalence is stated for closed proofs, from no hypothesis.  Indices
that satisfy the index interface are written out at finite lists of
constants; at the other tables with primitive recursive coders
indices with the interface exist and are given by an existential
(part~3 of \cref{thm:g2} as \S\ref{app:tr-g2} states it).

\subsection{Second incompleteness at a host}
\label{app:tr-g2}

\Cref{thm:g2} is an instance of a theorem about an arbitrary detector
list.  This subsection states that theorem with its five
assumptions, lists the derivability conditions that the assumptions
yield, gives the argument, and then the instance.

\subsubsection{The generic theorem}

\begin{defi}[Locale \isn{g2t}]
\label{def:tr-g2t}
The data are a detector list $L$ with compiled table $D_L$, a step
relation $\mathcal D$ (a relation between proof lists, contexts and
terms), and a relation $\Vdash_{\mathrm g}$ between contexts and terms of \rga (the subscript sets it apart from the restricted entailment $\trtR$ of a host).
The assumptions are:
\begin{description}
\item[\normalfont(fires; \isn{g2t\_fires})] the function that $D_L$
  computes is nonzero at the codes of $(P, \Gamma)$ and $c$ exactly
  when $\mathcal D(P, \Gamma, c)$;
\item[\normalfont(shift; \isn{g2t\_shift})] $D_L$ satisfies the
  shift law of the \iga development (\isn{rga.tblShift}), which the
  transformer laws use to move accepted nodes to other positions of
  a list;
\item[\normalfont(sub; \isn{g2t\_sub})] every detector of \rga's
  list is in $L$;
\item[\normalfont(strip; \isn{g2t\_strip})] $\Vdash_{\mathrm g}$ satisfies the
  rules of \rga, in the form of the locale \isn{gcalc\_strip} of the
  \iga development, in which the rules that discharge a hypothesis
  are stated for contexts of well-formed terms of \rga;
\item[\normalfont(proofs; \isn{g2t\_prf})] if $\Gamma \Vdash_{\mathrm g} c$ then
  some proof list $Q$ is a proof of $c$ from $\Gamma$ for the step
  relation $\mathcal D$.
\end{description}
\end{defi}

Write $\trtchk(p, c)$ for the checker compiled from $L$,
$\trtPrc(c) \equiv \exists q.\ \trtchk(q, c)$ for its provability
formula (\isn{g2\_syn.iPrcT}; in \rga's syntax
$\neg \forall q.\ \neg\,\trtchk(q, c)$), and
$\mathit{Con}_L \equiv \forall p.\ \neg\,\trtchk(p, \lceil 0 =
1\rceil)$, so that $\trtPrc(\lceil 0 = 1\rceil)$ is the term
$\neg\mathit{Con}_L$ (\isn{g2\_syn.iPrcT\_cEq01}).

\begin{thm}[Generic second incompleteness;
\isn{g2t.hg2\_goedel2}]
\label{thm:tr-g2gen}
\vp{classical}
Under the assumptions of \cref{def:tr-g2t}: if
$\emptyset \not\Vdash_{\mathrm g} 0 = 1$ then
$\emptyset \not\Vdash_{\mathrm g} \mathit{Con}_L$.
\end{thm}

The proof derives from the five assumptions the following conditions
(theory \isn{G2\_Locale}, locales \isn{g2\_syn}, \isn{g2\_ent},
\isn{g2\_acc}, \isn{g2\_con}) and then runs the argument from the
conditions alone.  Each of the conditions (NEC), (D3) and (EXPL) is
stated in \emph{transformer form}: a term $\tau$ that maps codes of
accepted proofs to codes of accepted proofs, uniformly in the
context.
\begin{center}
\small
\begin{tabular}{@{}lp{0.50\linewidth}p{0.30\linewidth}@{}}
\toprule
condition & statement & from\\
\midrule
(S) & $\trtchk$ commutes with substitution; $\trtchk(p, c)$ is
  well-formed when $p$, $c$ are; if $\Gamma \Vdash_{\mathrm g} p \NN$ and
  $\Gamma \Vdash_{\mathrm g} c \NN$ then $\Gamma \Vdash_{\mathrm g} \trtchk(p, c) \BB$ &
  strip; no datum of the table\\
(D1) & if $\emptyset \Vdash_{\mathrm g} \varphi$ then
  $\emptyset \Vdash_{\mathrm g} \trtchk(\bar k, \lceil\varphi\rceil)$ for some
  number $k$ & proofs, fires\\
(NEC) & if $A \Vdash_{\mathrm g} B$ then there is $\tau$ with: for all $\Delta$,
  $v$, if $\Delta \Vdash_{\mathrm g} v \NN$ and
  $\Delta \Vdash_{\mathrm g} \trtchk(v, \lceil A\rceil)$ then
  $\Delta \Vdash_{\mathrm g} \tau(v) \NN$ and
  $\Delta \Vdash_{\mathrm g} \trtchk(\tau(v), \lceil B\rceil)$ &
  proofs, fires, shift, sub\\
(D3) & for every $\varphi$ there is $\tau$ with: if
  $\Delta \Vdash_{\mathrm g} v \NN$ and
  $\Delta \Vdash_{\mathrm g} \trtchk(v, \lceil\varphi\rceil)$ then
  $\Delta \Vdash_{\mathrm g} \tau(v) \NN$ and $\Delta \Vdash_{\mathrm g}
  \trtchk(\tau(v), \lceil \trtPrc(\lceil\varphi\rceil)\rceil)$ &
  sub\\
(EXPL) & for every $g$ there is $\tau$ with: if $\Delta$ derives
  $u \NN$, $v \NN$, $\trtchk(u, \lceil g\rceil)$ and
  $\trtchk(v, \lceil \neg g\rceil)$ then
  $\Delta \Vdash_{\mathrm g} \tau(u, v) \NN$ and
  $\Delta \Vdash_{\mathrm g} \trtchk(\tau(u, v), \lceil 0 = 1\rceil)$ &
  shift, sub\\
(CON) & $\emptyset \not\Vdash_{\mathrm g} 0 = 1$ & hypothesis\\
\bottomrule
\end{tabular}
\end{center}

\paragraph{The conditions one by one.}
The transformers and their laws are theorems of the \iga
development, stated there for an arbitrary detector table (theory
\isn{Goedel\_Gen\_Transformers}, imported); each law is a derivation
of \rga, and the passage to $\Vdash_{\mathrm g}$ is the inclusion of \rga's
judgments in a calculus (\isn{gcalc.g\_via1}, \isn{gcalc.g\_via2},
\isn{gcalc.hg2\_g\_via4}).

(S) (\isn{g2t.hg2\_syn}).  The checker is a compiled index applied
to its two arguments, which gives the two syntactic laws
(\isn{rga.adi\_subf\_iChkD}, \isn{rga.adi\_wft\_iChkD}); \rga derives a
compiled index applied to numbers to be decided
(\isn{rga.adi\_hq\_iChkD}, moved by \isn{g2t.hg2\_chk\_dec}).

(D1) (\isn{g2t.hg2\_acc}).  By (proofs), $\emptyset \Vdash_{\mathrm g} \varphi$
gives a proof list $P$ of $\varphi$ from no hypothesis for
$\mathcal D$.  By (fires) the table fires at every position of $P$,
so the checker's computed value at $\lceil P\rceil,
\lceil\varphi\rceil$ is nonzero, and \rga derives
$\trtchk(\lceil P\rceil, \lceil\varphi\rceil)$
(\isn{rga.chkG\_iChkD\_proves\_sf}, \isn{g2t.hg2\_chk\_proves\_sf}).
The number $k$ is the code of $P$.

(NEC) (\isn{g2t.hg2\_ent\_axioms}, first part).  By (proofs),
$A \Vdash_{\mathrm g} B$ gives a proof list $Q$ of $B$ from the hypothesis $A$.
The transformer is $\tau(v) = \mathit{cut1M}_{Q,B} \cdot v \cdot v$:
a primitive recursive function that appends the numeral code of $Q$,
shifted, to the list $v$ and closes with a cut node.  Its law
(\isn{rga.G\_cut1M\_chk}, \isn{g2t.hg2\_chk\_cut1M}) uses (fires) for
the nodes of $Q$, (shift) for their verdicts at the shifted
positions, and (sub) for the cut detector.

(D3) (\isn{g2t.hg2\_ent\_axioms}, second part).  The transformer
(\isn{rga.d3SigmaAtD}) builds, from an accepted proof $v$ of $\varphi$,
an accepted proof of the sentence $\exists q.\ \trtchk(q,
\lceil\varphi\rceil)$; the condition is the formalized form of the
fact that a system derives the true instances of its checker's
acceptance formula.  The law (\isn{rga.chkG\_iChkD\_d3SigmaAt},
\isn{g2t.hg2\_chk\_d3}) uses (sub) only: of the detector list, the
law uses \rga's detectors.

(EXPL) (\isn{g2t.hg2\_ent\_axioms}, third part).  The transformer
(\isn{rga.goedelE}) appends the two lists and closes with the node of the
rule negE, which infers $0 = 1$ from $g$ and $\neg g$.  The law
(\isn{rga.G\_goedelE\_chk}, \isn{g2t.hg2\_chk\_goedelE}) uses (shift)
and the membership of the negE detector, from (sub).

The locale also instantiates three further layers (ex falso, the
condition D2 for modus ponens, a two-premise form of NEC;
\isn{g2t.hg2\_exf}, \isn{g2t.hg2\_d2}, \isn{g2t.hg2\_nec2}).  The
argument below does not use them: the condition D2 is not among the
conditions of \cref{thm:tr-g2gen}.

\paragraph{Proof of \cref{thm:tr-g2gen}} (\isn{g2\_con.goedel2\_textbook}).
All judgments are judgments of $\Vdash_{\mathrm g}$.
\begin{enumerate}
\item (Diagonal.)  Let $d$ be the coded diagonal substitution
  function (\isn{rga.g2DiagSub}), let
  $\delta \equiv \forall q.\ \neg\,\trtchk(q, d(v_1, v_1))$, let
  $s \equiv d(\lceil\delta\rceil, \lceil\delta\rceil)$ and
  $G \equiv \forall q.\ \neg\,\trtchk(q, s)$ (\isn{g2\_syn.goedelGT}).
  Then \rga derives $s = \lceil G\rceil$
  (\isn{rga.g2DiagSub\_closed}), hence so does $\Vdash_{\mathrm g}$
  (\isn{g2\_syn.goedelST\_eq}), so $G$ and
  $\neg\trtPrc(\lceil G\rceil)$ are interderivable, and so are
  $\neg G$ and $\trtPrc(\lceil G\rceil)$
  (\isn{g2\_syn.goedelT\_diag\_ent}, \isn{g2\_syn.goedelT\_diag\_neg\_ent}).
\item ($G$ is not derivable; \isn{g2\_acc.goedelGT\_refutes},
  \isn{g2\_con.goedel1}.)  Suppose $\emptyset \Vdash_{\mathrm g} G$.  By (D1),
  $\emptyset \Vdash_{\mathrm g} \trtchk(\bar k, \lceil G\rceil)$ for some $k$,
  and by step~1, $\emptyset \Vdash_{\mathrm g} \trtchk(\bar k, s)$.  The
  instance of $G$ at $\bar k$ is $\neg\,\trtchk(\bar k, s)$.  The
  rule negE gives $\emptyset \Vdash_{\mathrm g} 0 = 1$, against (CON).
\item ($\neg G$ entails $\neg\mathit{Con}_L$;
  \isn{g2\_ent.not\_goedelGT\_not\_con\_ent}.)  The following holds
  at every context.
  \begin{center}
  \small
  \begin{tabular}{@{}rlll@{}}
  \toprule
   & judgment & rule & from\\
  \midrule
  1 & $\neg G \Vdash_{\mathrm g} \trtPrc(\lceil G\rceil)$ & step~1 & \\
  2 & $\trtPrc(\lceil G\rceil) \Vdash_{\mathrm g}
       \trtPrc(\lceil\trtPrc(\lceil G\rceil)\rceil)$ & (D3) & \\
  3 & $\trtPrc(\lceil\trtPrc(\lceil G\rceil)\rceil) \Vdash_{\mathrm g}
       \trtPrc(\lceil\neg G\rceil)$ &
     (NEC) at $\trtPrc(\lceil G\rceil) \Vdash_{\mathrm g} \neg G$ & step~1\\
  4 & $\neg G \Vdash_{\mathrm g} \trtPrc(\lceil\neg G\rceil)$ & cut & 1, 2, 3\\
  5 & $\trtPrc(\lceil\neg G\rceil), \trtPrc(\lceil G\rceil) \Vdash_{\mathrm g}
       \trtPrc(\lceil 0 = 1\rceil)$ & (EXPL) & \\
  6 & $\neg G \Vdash_{\mathrm g} \neg\mathit{Con}_L$ & cut & 1, 4, 5\\
  \bottomrule
  \end{tabular}
  \end{center}
  Lines~2, 3 and~5 pass from a transformer to an entailment between
  provability formulas (\isn{g2\_syn.iPrcT\_transfer},
  \isn{g2\_syn.iPrcT\_transfer2}; \isn{g2\_ent.D3\_entT},
  \isn{g2\_ent.ent\_necT}, \isn{g2\_ent.D3G\_entT},
  \isn{g2\_ent.expl\_entT}): open the existential hypothesis at a
  fresh variable $v$, apply the transformer law at the context with
  $v \NN$ and $\trtchk(v, \cdot)$, and introduce the existential at
  $\tau(v)$.  These passages use no decidedness of the checker; condition (S) is used in step~4, through \isn{g2\_syn.iPrcT\_dec}.
\item ($\mathit{Con}_L$ entails $G$;
  \isn{g2\_ent.goedelGT\_under\_ConT\_textbook}.)  Step~3 at the
  empty context reads $\trtPrc(s) \Vdash_{\mathrm g} \neg\mathit{Con}_L$, since
  $\neg G$ is $\trtPrc(s)$ as a term.  Contraposition is admissible
  for an existential hypothesis with a decided body
  (\isn{gcalc\_sig\_strip.sigma\_contrapos}, with
  \isn{g2\_syn.iPrcT\_dec}), so
  $\neg\neg\mathit{Con}_L \Vdash_{\mathrm g} \neg\trtPrc(s)$.  With
  $\mathit{Con}_L \Vdash_{\mathrm g} \neg\neg\mathit{Con}_L$ this gives
  $\mathit{Con}_L \Vdash_{\mathrm g} \neg\neg G$, and double negation
  elimination gives $\mathit{Con}_L \Vdash_{\mathrm g} G$.
\item If $\emptyset \Vdash_{\mathrm g} \mathit{Con}_L$, a cut with step~4 gives
  $\emptyset \Vdash_{\mathrm g} G$, against step~2.
\end{enumerate}
\Cref{thm:tr-g2gen} follows because $\mathit{Con}_L$ of
\cref{def:tr-g2t} is the term $\mathit{ConT}$ of the conditions
(\isn{g2\_syn.ConT\_def}).

\subsubsection{The instance at a host}

The G\"odel sentence $G$ and the sentence $\mathit{Con}_T$ are
sentences of \rga, and the argument runs in a calculus over \rga's
language.  The host's entailment is defined at contexts and
conclusions of the extended language.  The instance therefore takes
for $\Vdash_{\mathrm g}$ the \emph{filtered entailment} of the host:
\[
  \Gamma \Vdash_T c \quad\text{iff}\quad
  \Gamma^{\circ} \hst{T} c \text{ and $c$ is a well-formed term of \rga,}
\]
where $\Gamma^{\circ}$ is the set of the well-formed terms of \rga
in $\Gamma$.

\begin{lem}[The filtered entailment; \isn{sri\_host.hg2\_filt\_strip},
\isn{sri\_host.hg2\_filt\_le}, \isn{sri\_host.hg2\_filt\_empty},
\isn{sri\_host.hg2\_filt\_prf}]
\label{lem:tr-filt}
\vp{classical}
In every host: (1) $\Vdash_T$ satisfies (strip); (2) if
$\Gamma \Vdash_T c$ then $\Gamma \hst{T} c$; (3)
$\emptyset \Vdash_T c$ exactly when $\emptyset \hst{T} c$ and $c$ is
a well-formed term of \rga; (4) if $\Gamma \Vdash_T c$ then some
proof list is a proof of $c$ from $\Gamma$ in the host.
\end{lem}

\paragraph{Proof.}
(1) The restricted entailment satisfies the rules of \rga
(\isn{sri\_host.sgv\_gcalc}, \cref{lem:tr-entR}), and for every such relation
the relation with filtered contexts satisfies (strip)
(\isn{gcalc.hg2\_filter\_strip}): the rules that extend the context
extend the context by a well-formed term of \rga, which the filter
keeps, and a variable that is fresh for $\Gamma$ is fresh for
$\Gamma^{\circ}$.  (2) is weakening from $\Gamma^{\circ}$ to
$\Gamma$.  (3) holds because the filter of the empty context is
empty.  (4) is (2) and the definition of entailment by proof lists.

\medskip
\noindent\textbf{\Cref{thm:g2}} (\isn{sri\_tab\_re.hg2\_host\_g2t},
\isn{sri\_tab\_re.hg2\_goedel2\_host},
\isn{sri\_tab\_re.hg2\_goedel2\_fin}; for part~3,
\isn{sri\_tab\_rev.hgt\_goedel2\_ix}, \isn{sri\_tab\_re.hgt\_ix\_ex},
\isn{sri\_tab\_rev.hgt\_goedel2\_tab}).
\vp{classical}
\emph{Let $T$ be a table with primitive recursive coders.
\begin{enumerate}
\item If the indices $\mathit{Mi}$, $\mathit{Ar}$, $\mathit{Tm}$
  satisfy the index interface of $T$ and
  $\emptyset \nhst{T} 0 = 1$, then
  $\emptyset \nhst{T} \mathit{Con}_T$, where $\mathit{Con}_T$ is the
  consistency sentence of the checker at these indices.
\item If the set of constants of $T$ is the set of a finite list and
  the order package is valued, then
  $\emptyset \nhst{T} \mathit{Con}_T$ for the checker at the indices
  of the finite list.
\item If the order package is valued, then for all indices
  $\mathit{Mi}$, $\mathit{Ar}$, $\mathit{Tm}$ that satisfy the index
  interface of $T$, $\emptyset \nhst{T} \mathit{Con}_T$ for the
  checker at these indices, and the equivalence of
  \cref{lem:faithful} holds for that checker.  Indices that satisfy
  the index interface of $T$ exist.  So there are indices with the
  interface at which both statements hold.
\end{enumerate}}

\paragraph{Proof.}
Part~1.  Under the index interface the host is an instance of
\cref{def:tr-g2t} with the host's detector list, the host's step
relation and the filtered entailment (\isn{sri\_tab\_re.hg2\_host\_g2t}):
\begin{center}
\small
\begin{tabular}{@{}lll@{}}
\toprule
assumption & discharged by & uses the index interface\\
\midrule
(fires) & step~1 of the proof of \cref{lem:faithful}
  (\isn{sri\_tab\_re.c3x\_hostLg\_fires\_iff}) & yes\\
(shift) & \isn{rga.tblShift\_hostLg} & no\\
(sub) & \isn{rga.hostL\_drv} & no\\
(strip) & \cref{lem:tr-filt}(1) & no\\
(proofs) & \cref{lem:tr-filt}(4) & no\\
\bottomrule
\end{tabular}
\end{center}
By \cref{lem:tr-filt}(3) the hypothesis is
$\emptyset \not\Vdash_T 0 = 1$; \cref{thm:tr-g2gen} gives
$\emptyset \not\Vdash_T \mathit{Con}_T$; and since
$\mathit{Con}_T$ is a well-formed term of \rga,
\cref{lem:tr-filt}(3) gives $\emptyset \nhst{T} \mathit{Con}_T$.

Part~2.  The index interface holds at the indices of the finite list
(\isn{sri\_tab.c3x\_ix\_fin}).  The host over a valued order package
does not derive $0 = 1$ from no hypothesis
(\isn{sgf\_hostv.sgf\_consistent}, the instance of
\cref{thm:sound}); this step is the only use of the hypothesis that
the package is valued.  Part~1 applies.

Part~3.  The first statement (\isn{sri\_tab\_rev.hgt\_goedel2\_ix})
is part~1 with its consistency hypothesis discharged as in part~2,
at an arbitrary choice of indices with the interface, together with
\cref{lem:faithful} in its general form
(\isn{sri\_tab\_re.c3x\_hostLg\_faithful}).  For the existence of
indices (\isn{sri\_tab\_re.hgt\_ix\_ex}), the coders of $T$ are
primitive recursive functions for membership, for the arity and for
the code of the antecedent at a coded list of slots.  From them three
functions of two arguments are primitive recursive: the membership
test of the second argument $k$, the arity of $k$, and the code of
the antecedent of $\kc k$ at the list of the variables
$v_0, \dots, v_{\ar(\kc k) - 1}$.  Every primitive recursive function
is computed by some index, and at the first argument $0$ the three
indices so obtained compute the functions of
Definition~\ref{def:tr-ix}.  The third statement
(\isn{sri\_tab\_rev.hgt\_goedel2\_tab}) combines the two.  Its
indices are given by an existential: the proof does not write the
indices out, unlike the indices of a finite list in part~2, and the
sentence $\mathit{Con}_T$ of the third statement is the sentence of
the checker at indices so given.

\paragraph{Where the index interface and the coded antecedent enter.}
The index interface is used in one assumption, (fires), and (fires)
is used in two conditions: in (D1), to see that the checker accepts
the code of a proof of the host, and in (NEC), for the nodes of the
appended proof list $Q$.  In both places the proof list at hand may
contain steps by rules (I) and (E), and the detectors of these rules
accept such a step by comparing with the coded substitution instance
of the template $\mathit{Tm}(k)$; the interface equation
$\mathit{Tm}(k) = \lceil\ante(\kc k, \vec v\,)\rceil$ is what makes
that instance the code of the antecedent.  The conditions (S), (D3)
and (EXPL) do not use the index interface: their proofs concern the
checker as a compiled index, proofs in \rga, and \rga's detectors,
and (EXPL) also the shift law, which holds at every host.

\paragraph{Relation to the body's proof idea.}
The body's proof idea names three properties of the checker, that the
checker fires exactly at the steps of the system, contains \rga's
detectors and satisfies the shift law.  The generic theorem as stated in the theory has two
further assumptions, (strip) and (proofs), which hold at
every host without a hypothesis on the table.

\subsubsection{What is not shown}

The theorem is about the consistency sentence of one checker, the
checker compiled from the host's detector list at the given indices,
and about derivability from no hypothesis.  The filtered entailment
is used inside the argument only; the conclusion is transferred to
the host's own entailment at the empty context, and the argument
makes no statement about contexts with rule-implications.  The
development also proves internal forms at the host
(\isn{sri\_tab\_re.hg2\_goedel2\_internal\_host},
\isn{sri\_tab\_re.hg2\_goedel2\_sentence\_host}: from
$\mathit{Con}_T$ the host derives
$\neg\trtPrc(\lceil\mathit{Con}_T\rceil)$); these are not part of
\cref{thm:g2} and are not proved here.  The transformer laws of the
\iga development, the diagonal equation and the detectors'
equivalences are cited and not transcribed.

\providecommand{\famU}[1]{\kc U_{#1}}                         %
\providecommand{\famH}[1]{\kc H_{#1}}                         %
\providecommand{\fampt}[3]{\mathrm{pt}(#1, #2, #3)}           %
\providecommand{\famq}[1]{\lceil #1 \rceil}                   %
\providecommand{\famHyp}[1]{\mathrm{Hyp}_{#1}}                %
\providecommand{\famapp}{\mathrm{app}}                        %
\providecommand{\famnum}{\mathrm{num}}                        %
\providecommand{\famTa}{\Tr_{\mathsf a}}                      %
\providecommand{\famTb}{\Tr_{\mathsf b}}                      %
\providecommand{\famSa}{\mathcal S_{\mathsf a}}               %
\providecommand{\famSb}{\mathcal S_{\mathsf b}}               %
\providecommand{\famM}{M}                                     %
\providecommand{\famHR}{\mathrm{HR}}                          %
\providecommand{\famChk}[1]{\mathrm{Chk}_{T_{#1}}}            %

\subsection{The family of tables and the union table}
\label{app:fam-family}

This section proves \cref{thm:family} and the statements of the
paragraph on the union table in \S\ref{sec:family}. The theorem has
four parts of different kinds. Parts~3 and~4 are classical facts
about the tables: every $\Tn n$ is a table, the tables include each
other, the checkers are faithful, and no host of the family derives
$0 = 1$ (\S\ref{app:fam-tables}). Part~2 is second incompleteness at
each member, an instance of \cref{thm:g2} (\S\ref{app:fam-g2}).
Part~1 is, for each $n$, a derivation in the host at $\Tn{n+1}$. Its
proof instantiates the fold of \S\ref{app:tr-fold}, in the form of
\S\ref{app:tr-generic}, at a
generated truth term (\S\ref{app:fam-kit}), adds two arms for the
detectors of rules (I) and (E) (\S\ref{app:fam-arms}), and discharges
the two premises of these arms: one by an inclusion of truth terms
(\S\ref{app:fam-incl}), one by the guarded transfer
(\S\ref{app:fam-transfer}). \S\ref{app:fam-step} assembles the step,
and \S\ref{app:fam-union} treats the union table.

\paragraph{Isabelle names.}
The conventions on Isabelle names are those of the head of this
appendix.  The locales of this section are \isn{c3x\_trc} and
\isn{c3x\_trcC}, their forms \isn{c3x\_trcG} and \isn{c3x\_trcCG},
which add the assumption on the bound list, \isn{c3x\_pair},
\isn{c3x\_cnvG}, \isn{c3x\_fk0}, \isn{c3x\_fk}, \isn{c3x\_fkS} and
\isn{c3x\_fkU}; their assumptions
(the names that begin with \isn{kx\_} and \isn{cvg\_}) are written
without a qualifier.  Two names are declared at the top level: the
type \isn{c3sp} and the fact \isn{c3x\_fkU\_of\_fk0}.

\paragraph{The host and the bound list.}
Every host of this section is the host of Definition~\ref{def:host}:
the fixed-point rule as the extra rule, and the empty bound list.
All tables are tables over the numeral package, with the comparison
term $\ltn$ and the order of the numbers. The numeral package is
valued (\isn{rga.sri\_ordv\_num}).

\subsubsection{The data of the family}
\label{app:fam-data}

The main text describes the generated truth term in words. The
proofs below use its definition, which is recalled first.

\paragraph{Points.}
\iga's truth term $\Tr$ is a fixed point $\fix\,\Phi$ of a body
$\Phi$ that is a disjunction of 22 clauses, and $\Tr$ is applied to
\emph{points}. A point is the code $\fampt{g}{c}{r}$ of a triple of
numbers (\isn{rga.trP}). At the tag $g = 0$ the point reads ``the
term coded by $c$ has the value $r$'', and at the tag $g = 1$ it
reads ``the term coded by $c$ has the head coded by $r$''. A point
with the tag $0$ is a \emph{value point} and a point with the tag $1$
a \emph{head point}. So $\Tr \cdot \fampt{0}{c}{1}$ says that the
term coded by $c$ is true. The head and value points mirror the two
relations of Definition~\ref{def:app-eval}. Codes of terms are
numbers; $\famq{t}$ is the numeral of the code of the term $t$,
$\famapp(t, b)$ is the code of an application built from the codes
$t$ and $b$ by a term of \rga, and $\famnum(w)$ is the code of the
numeral of $w$, as a term of \rga in $w$.

\begin{defi}[Specifications and the generated truth term;
\isn{c3sp}, \isn{rga.c3xVI\_def}, \isn{rga.c3xPhi\_def},
\isn{rga.c3xTr\_def}]
\label{def:fam-spec}
A \emph{specification} of a table constant is a tuple
$\mathit{sp} = (\kc k, a, \kc u, A, S, R)$: the constant $\kc k$; its
arity $a$; a constant $\kc u$, the constant at which the value clause
of $\kc k$ places its rule-implication; a term $A(\vec w)$ in $a$
arguments, the \emph{antecedent code}; a finite list $S(\vec w)$ of
terms, the \emph{side conjuncts}; and a list of terms $R(\vec w, d)$,
the \emph{slot list}. A specification contributes $a + 1$ \emph{head
clauses} and one \emph{value clause}. Write $P$ for the variable of
the body that stands for the fixed point.
\begin{itemize}
\item The head clause with $i$ slots, $0 \le i \le a$, says that the
  code of $\kc k$ applied to $i$ slot codes has, as its head, the
  constant $\kc k$ with these $i$ slot codes collected; for $i > 0$
  the clause refers through $P$ to the head point of the code with
  $i - 1$ slots (\isn{rga.c3xHI\_def}). These clauses mirror the
  clause (H5).
\item The value clause holds at a point $p$ when there are numbers
  $t$, $b$, $\vec s$, $\vec w$ with
  \begin{enumerate}
  \item[(i)] $p = \fampt{0}{\famapp(t, b)}{1}$;
  \item[(ii)] $P$ at the head point ``$t$ has the head $\kc k$ with
    the slot codes $\vec s\,$'';
  \item[(iii)] $P$ at each value point $\fampt{0}{s_i}{w_i}$: the
    slot coded by $s_i$ has the value $w_i$;
  \item[(iv)] every side conjunct of $S(\vec w)$;
  \item[(v)] with $d = \fampt{0}{A(\vec w)}{1}$ and
    $m = \fampt{0}{b}{1}$, the rule-implication
    \[
       \ri{\kc u}{R(\vec w, d)}{P \cdot m} .
    \]
  \end{enumerate}
\end{itemize}
For a list $\mathcal S$ of specifications, $\Phi_{\mathcal S}$ is the
disjunction of the 22 clauses of $\Phi$ followed by the clauses of
the members of $\mathcal S$, and the \emph{generated truth term} is
$\Tr_{\mathcal S} \equiv \fix\,\Phi_{\mathcal S}$. At the empty list,
$\Tr_{\mathcal S}$ is $\Tr$ (\isn{rga.c3xTr\_Nil}).
\end{defi}

The value clause is the clause that the main text describes: the
code of $\ri{\kc k}{\vec s}{b}$ is true when the slots have values
and a rule-implication of the host holds whose consequent is the
truth of the code of $b$. The definition shows one detail that the
description in \S\ref{sec:family} leaves out. The rule-implication of
(v) is taken at the constant $\kc u$ and the slot list $R(\vec w, d)$
of the specification, and $d$ is the point which says that the
antecedent code $A(\vec w)$ is true. In the family below,
$\kc u$ is the truth constant of the rank of $\kc k$ and the slot
list is the one slot $d$, for $\kc k$ a truth constant and for
$\kc k$ a hypothesis-list companion alike. The form
$\ri{\kc k}{\vec w}{\cdots}$ of the main text is therefore to be read
as ``a rule-implication whose antecedent is the truth of the code of
the antecedent of $\kc k$ at the values $\vec w\,$''; the two forms
of the antecedent are related by the premises (IN) and (CO) of
\S\ref{app:fam-arms}.

\begin{defi}[The family; \isn{rga.stwS}, \isn{rga.stwT\_def},
\isn{rga.stwE\_def}, \isn{rga.stwAr\_def}, \isn{rga.stwLv\_def},
\isn{rga.stwAnte\_def}]
\label{def:fam-family}
The constant $\famU j$ has the code $10 + 2j$ and $\famH j$ the code
$11 + 2j$. One recursion in HOL defines a list $\mathcal S_n$ of
specifications and a truth term $\Tr_n$ for every $n$:
\[
  \mathcal S_0 = [\,], \qquad
  \mathcal S_{n+1} = \mathcal S_n \,@\,
     \bigl[\,(\famU n, 1, \famU n, A^{\kc U}_n, [\,], [d]),\
             (\famH n, 2, \famU n, A^{\kc H}_n, [\,], [d])\,\bigr],
  \qquad
  \Tr_n = \Tr_{\mathcal S_n} .
\]
The antecedent codes are
$A^{\kc U}_n(w) = \famapp(\famq{\Tr_n}, \famnum(w))$, the code of
$\Tr_n \cdot \bar w$ as a term in $w$, and $A^{\kc H}_n(w_1, w_2)$,
the code of $\famHyp{n}(\bar w_1, \bar w_2)$ as a term in $w_1, w_2$,
built from the code numeral of $\famHyp{n}(x_0, x_1)$ by two coded
substitutions (\isn{rga.c3x\_AUg\_def}, \isn{rga.c3x\_AUHg\_def},
\isn{rga.c3x\_spT\_def}). Here $\famHyp{n}(z, h)$ is the term which
says that every entry of the coded hypothesis list $h$ is true under
the coded environment $z$, for the truth term $\Tr_n$. The tables are
\[
  E_n = \{\famU j, \famH j : j \le n\}, \quad
  \ar(\famU j) = 1,\ \ar(\famH j) = 2, \quad
  \lv(\famU j) = \lv(\famH j) = j,
\]
\[
  \ante(\famU j, d) = \Tr_j \cdot d, \qquad
  \ante(\famH j, z, h) = \famHyp{j}(z, h),
\]
and $\Tn n = (E_n, \ar, \lv, \ante)$. The functions $\ar$, $\lv$ and
$\ante$ are single functions on all codes and do not depend on $n$.
\end{defi}

So $\mathcal S_n$ lists the constants of rank below $n$, which are
the constants of $\Tn{n-1}$ for $n > 0$; $\Tr_n$ is the truth term
generated for these constants; and $\Tr_0 = \Tr$
(\isn{rga.stw\_T\_0}). The specification of $\famH j$ places its
rule-implication at $\famU j$, as the specification of $\famU j$
does. No specification of the family has a side conjunct.

\begin{lem}[Facts of the lists; \isn{rga.stw\_S\_mem},
\isn{rga.stw\_S\_k}, \isn{rga.stw\_dist}, \isn{rga.stw\_S\_sub},
\isn{rga.stw\_T\_closed}, \isn{rga.stw\_T\_wftx},
\isn{rga.stw\_T\_ok}]
\label{lem:fam-list}
\vp{classical}
For all $j$ and $n$:
\begin{enumerate}
\item a specification belongs to $\mathcal S_n$ iff it is one of the
  two specifications of some rank $j < n$;
\item the constants of $\mathcal S_n$, in the order of the list, are
  the codes $10, \ldots, 9 + 2n$, so they are pairwise distinct;
\item for $j \le n$ the members of $\mathcal S_j$ are members of
  $\mathcal S_n$;
\item $\Tr_j$ is closed, and $\Tr_j$ is well-formed in the language
  extended by the constants of rank below $j$;
\item every table constant that occurs in $\Tr_j$ has rank below $j$.
\end{enumerate}
\end{lem}

\paragraph{Proof.}
Parts~1 to~3 are inductions on $n$ along the recursion. For part~4,
the generated truth term of a list of specifications is closed when
each specification satisfies a condition on the variables of $A$, $S$
and $R$ (\isn{rga.c3x\_closed\_Tr}), and it is well-formed over a set
of constants when $\kc k$ and $\kc u$ belong to the set and the three
components are well-formed (\isn{rga.c3x\_wftx\_Tr}). The two
specifications of a rank satisfy both conditions at every truth term
in the place of $\Tr_n$, because the antecedent codes are built from
closed code numerals and the argument variables
(\isn{rga.c3x\_spT\_vr}, \isn{rga.c3x\_spT\_wf}). Part~5 follows from
part~4: a constant with a code in $10, \ldots, 9 + 2j$ has rank below
$j$ (\isn{rga.stw\_Lv\_low}). These five facts are bookkeeping about
lists and codes.

\subsubsection{The tables, their inclusions, and parts~3 and~4}
\label{app:fam-tables}

\begin{lem}[Each $\Tn n$ is a table; \isn{rga.stw\_tab\_lv},
\isn{rga.stw\_host}]
\label{lem:fam-tab}
\vp{classical}
For every $n$, $\Tn n$ is a table without self-mention over the
numeral package.
\end{lem}

\paragraph{Proof.}
By the criterion of \cref{prop:scan}, in the form whose conclusion
also records the scan condition (\isn{rga.sri\_tab\_lvI}). The four
conditions are checked for a constant of rank $j \le n$.
\begin{enumerate}
\item The codes are at least $10$.
\item Substitution commutes with the antecedents because $\Tr_j$ is
  closed (\cref{lem:fam-list}(4)): $\sigma(\Tr_j \cdot d) = \Tr_j
  \cdot \sigma d$, and likewise for $\famHyp{j}(z, h)$, which is built
  from $\Tr_j$ and the two slots (\isn{rga.subf\_HypT}).
\item $\Tr_j$ is well-formed in the language extended by the
  constants of rank below $j$, which are constants of $E_n$, and
  well-formedness is monotone in the set of constants. So
  $\Tr_j \cdot d$ and $\famHyp{j}(z, h)$ are well-formed over $E_n$
  when the slots are.
\item Let every table constant in the slots have rank below $j$. The
  antecedent consists of $\Tr_j$, whose table constants have rank
  below $j$ by \cref{lem:fam-list}(5), of the slots, and of constants
  of \rga (\isn{rga.c3x\_ok\_HypT} for the companion).
\end{enumerate}
The criterion concludes that $\Tn n$ is a table and records the
scan condition, condition~4 at arbitrary slots, with the table.

\begin{lem}[Inclusion of tables; \isn{sri\_incl.sgf\_inc\_derives},
\isn{sri\_incl.sgf\_inc\_entails}]
\label{lem:fam-inc}
\vp{classical}
Let $T = (E, \ar, \lv, \ante)$ and $T' = (E', \ar', \lv', \ante')$
be tables over one order package with $E \subseteq E'$ such that
$\ar'$ and $\ar$ agree on $E$ and $\ante'$ and $\ante$ agree at every
constant of $E$ and slots of its arity; the ranks are not compared.
Then, at every bound list, every step of the host at $T$ is a step
of the host at $T'$ with the same proof list, context and
conclusion, and $\Gamma \hst{T} c$ implies $\Gamma \hst{T'} c$.
\end{lem}

\paragraph{Proof.}
The step relation is a union of rows, and each row is checked. The
side conditions of the rows of \rga read over the extended language
are well-formedness over $E$ and head steps over $E$, and both are
monotone in the set of constants (\isn{sri\_incl.sri\_inc\_wrows},
\isn{sri\_incl.sri\_inc\_nind}). A step by rule (I) at $\kc k \in E$
with slots $\vec t$ is a step by rule (I) of $T'$: $\kc k \in E'$,
the length of $\vec t$ is $\ar'(\kc k)$, and the discharged
antecedent $\ante'(\kc k, \vec t\,)$ is $\ante(\kc k, \vec t\,)$
(\isn{sri\_incl.sri\_inc\_I}, \isn{sri\_incl.sri\_inc\_IB}); rule (E)
is treated in the same way. For the fixed-point rule, the grammar of
admitted bodies has one clause that depends on the table, the clause
for a rule-implication, which asks membership and arity at a
constant; a body admitted at $T$ is admitted at $T'$
(\isn{sri\_incl.sgf\_inc\_pos}), and the well-formedness conditions
of the rule are monotone (\isn{sri\_incl.sgf\_inc\_gfix}). The
statement about judgments follows because a valid proof list of the
host at $T$ is a valid proof list of the host at $T'$. No soundness
fact is used.

\medskip
\noindent\textbf{\Cref{thm:family}, part~3}
(\isn{rga.stw\_incl}, \isn{rga.stw\_incl\_entails},
\isn{rga.stw\_incl\_le}).
\vp{classical}
\emph{For $m \le n$, every step of the host at $\Tn m$ is a step of
the host at $\Tn n$, with the same proof list, at every context and
conclusion; hence $\Gamma \hst{\Tn m} c$ implies
$\Gamma \hst{\Tn n} c$.}

\paragraph{Proof.}
The tables $\Tn m$ and $\Tn n$ satisfy the hypotheses of
\cref{lem:fam-inc} (\isn{rga.stw\_incl\_tab}): both are tables by
\cref{lem:fam-tab}, $E_m \subseteq E_n$, and the arities and
antecedents are the same functions. The mechanization states the
case $n = m + 1$ and the case $m \le n$ separately; the second case
is proved from the inclusion of tables and not by induction on $n$.
The contexts are arbitrary: no condition on the language of the
context is used.

\medskip
\noindent\textbf{\Cref{thm:family}, part~4}
(\isn{rga.stw\_faithful}, \isn{rga.stw\_consistent}).
\vp{classical; derivations in RGA}
\emph{For every $n$, every proof list $P$ and every term $c$, \rga
derives $\famChk n(\famq P, \famq c)$ from no hypothesis if and only
if $P$ is a proof of $c$ from no hypothesis in the host at $\Tn n$.
And $\emptyset \nhst{\Tn n} 0 = 1$.}

\paragraph{Proof.}
The checker $\famChk n$ is the checker of \S\ref{sec:goedel} for the
list of the constants of $\Tn n$ in the order of their codes. The set
$E_n$ is finite, so $\Tn n$ is a table with primitive recursive
coders (\isn{rga.stw\_tab\_re}, by \isn{rga.sri\_tab\_re\_fin}), and
the first statement is \cref{lem:faithful} at this table and list
(\isn{sri\_tab\_re.c3x\_hostLg\_faithful\_fin}); the proof of that
lemma is not repeated here. The second statement is part~3 of
\cref{thm:sound} at the table $\Tn n$ and the numeral package
(\isn{sgf\_hostv.sgf\_consistent}). The proof of consistency does not
use part~1 of the theorem.

\subsubsection{Part~2: second incompleteness at each member}
\label{app:fam-g2}

Write $\Sn n \equiv \forall p.\ \neg\,\famChk n(p, \famq{0 = 1})$. In
the mechanized statements $\Sn n$ is written out as a term: the
compiled checker of the detector list of the host, at three indices
that are finite tables over the list of codes $10, \ldots, 11 + 2n$.
The three indices compute membership in $E_n$, the arity, and the
code of the antecedent at variable slots
(\isn{rga.finMemIdx}, \isn{rga.finTabIdx}).

\medskip
\noindent\textbf{\Cref{thm:family}, part~2}
(\isn{rga.stw\_goedel2}).
\vp{classical}
\emph{For every $n$, $\emptyset \nhst{\Tn n} \Sn n$.}

\paragraph{Proof.}
Part~2 is \cref{thm:g2} (\isn{sri\_tab\_re.hg2\_goedel2\_fin}) at the
table $\Tn n$: the table has primitive recursive coders, its set of
constants is the set of the list of codes above, and the numeral
package is valued. The sentence of that theorem at these data is,
term for term, the sentence $\Sn n$ of part~1. The consistency of the
host at $\Tn n$, which the generic theorem uses, is discharged inside
\cref{thm:g2} by \cref{thm:sound}. The proof does not use part~1; the
mechanization checks this by a test on the dependencies of
\isn{rga.stw\_goedel2}.

\subsubsection{The kit at the family}
\label{app:fam-kit}

Part~1 is obtained from the fold of \S\ref{app:tr-fold}, in the
form that is generic in the truth term (\S\ref{app:tr-generic}). This
subsection states what is used from that development and proves that
the family provides the data.

\paragraph{Cited: the kit and the fold.}
The generic fold is carried out in a chain of locales. The base
locale (\isn{c3x\_fk0}) fixes the following data.
\begin{itemize}
\item A host at a table $T$ and a list $\mathcal S$ of
  specifications of constants of $T$ whose components satisfy the
  conditions on variables and well-formedness of
  \cref{lem:fam-list}(4) (\isn{c3x\_trcC}), together with a condition
  on the bound list (\isn{c3x\_trcCG}) that holds when the bound
  list is empty, as it is here. The truth term of the
  fold is $\Tr_{\mathcal S}$.
\item Two constants of $T$ for the truth of a node of a coded proof.
  The constant $\kc k_{\kc H}$ has the antecedent ``every entry of
  the hypothesis list is true under the environment'' for
  $\Tr_{\mathcal S}$, as an equation of terms (\isn{kx\_kHa}). The
  constant $\kc k_{\kc T}$ is given by two admissible rules and a
  side formula $s(d)$: from $d\NN$, $s(d)$ and
  $\Tr_{\mathcal S} \cdot d$ infer $\ante(\kc k_{\kc T}, d)$
  (\isn{kx\_kT\_I}), and from $d\NN$ and $\ante(\kc k_{\kc T}, d)$
  infer $\Tr_{\mathcal S} \cdot d$ (\isn{kx\_kT\_E}).
\item A \emph{checked table}: a set $E_0$ of constants of $T$ that is
  the set of the constants of $\mathcal S$, with three indices of
  primitive recursive functions that compute membership in $E_0$, the
  arity and the code of the antecedent at variable slots, and a
  finite list of the members of $E_0$ with a rule of \rga for case
  distinction along the list (\isn{kx\_ix\_mem}, \isn{kx\_ix\_ar},
  \isn{kx\_ix\_tm}, \isn{kx\_ixN\_inv}).
\item The \emph{template identity} (\isn{kx\_NA}): for every
  specification of $\mathcal S$ and numbers $\vec w$, the host
  derives that the antecedent code $A(\vec w)$ equals the coded
  substitution of the numerals of $\vec w$ into the code of the
  antecedent of $\kc k$ at variable slots. This identity ties the
  specification to the coded antecedent that the checker reads.
\end{itemize}
The last locale of the chain (\isn{c3x\_fkU}) adds a guard on coded
substitutions, an index of a head-reduction function, and 38
assumptions, the \emph{kit}: the laws of the truth term clause by
clause, determinacy of values, the head steps in both directions,
and a congruence. The following three facts are cited; their proofs
are not transcribed in this section.
\begin{enumerate}
\item[(K1)] \vp{classical} Every instance of the base locale is an
  instance of the last locale of the chain, at the guard that tests
  a coded substitution with the decider of the language of all
  constants, and at every index of a head-reduction function
  (\isn{c3x\_fkU\_of\_fk0}, a top-level fact). The 38 assumptions are theorems about
  every generated truth term.
\item[(K2)] \vp{classical; an admissible rule of the host of the kit} If the guard holds
  at the empty substitution and every detector of a detector list $L$
  has an \emph{arm}, then the host derives
  $\forall p.\ \neg\,\mathrm{Chk}_L(p, \famq{0 = 1})$ from no
  hypothesis, for the checker compiled from $L$
  (\isn{c3x\_fk.c3x\_hCon}). An arm of a detector $D$ is the
  statement that, in every well-formed context, if $D$ fires at a
  node of an accepted coded proof and the earlier nodes are true,
  then the node is true (\isn{c3x\_fk0.c3xSnd\_def}). A node is true
  when, for every coded substitution that the guard accepts and that
  closes the node, the rule-implication at $\kc k_{\kc H}$ from the
  truth of the node's hypotheses to the truth of the node's
  conclusion holds; truth is truth for $\Tr_{\mathcal S}$.
\item[(K3)] \vp{classical; admissible rules of the host of the kit} The
  detectors of \rga, the detectors of the rows read over the extended
  language and the detector of the fixed-point rule have arms.  Under
  the premises (SC), (IN) and (CO) of Definition~\ref{def:fam-prem},
  distinct constants and the side condition below, these arms and the
  two arms of \cref{prop:fam-arms} are collected into an arm for every
  detector of the list (\isn{c3x\_fkU.c3x\_snd\_hostLI}, without (CO)
  and without the detector of rule (E);
  \isn{c3x\_fkU.c3x\_snd\_hostL}, the whole list).
  The arm of the fixed-point detector uses the two rules of
  $\kc k_{\kc T}$ and the side formula $s$ at one point; when
  $s(d)$ is $d\NN$, that use is discharged
  (\isn{c3x\_fk0.c3x\_STD\_of\_N}).
\end{enumerate}

\begin{lem}[The kit at the family; \isn{rga.stw\_fk0},
\isn{rga.stw\_fkU}]
\label{lem:fam-kit}
\vp{classical}
For every $n$ the following data form an instance of the base locale,
and hence, by (K1), of the whole chain: the host at $\Tn{n+1}$; the
list $\mathcal S_{n+1}$, so that the truth term of the fold is
$\Tr_{n+1}$; $\kc k_{\kc T} = \famU{n+1}$ and
$\kc k_{\kc H} = \famH{n+1}$; the side formula $s(d) \equiv d\NN$;
the checked table $E_0 = E_n$ with the three finite indices and the
list of codes $10, \ldots, 11 + 2n$.
\end{lem}

\paragraph{Proof.}
The assumptions of the base locale are checked one by one.
\begin{itemize}
\item \emph{The list.} The specifications of $\mathcal S_{n+1}$ are
  specifications of the constants of rank at most $n$, which belong
  to $E_{n+1}$, with the arities of the table, and they satisfy the
  conditions on variables and well-formedness
  (\isn{rga.stw\_trcC\_top}, from \cref{lem:fam-list}); the condition
  on the bound list holds because the list is empty
  (\isn{rga.stw\_trcCG\_top}).
\item \emph{The two constants.} By
  Definition~\ref{def:fam-family},
  $\ante(\famH{n+1}, z, h) = \famHyp{n+1}(z, h)$, which is the
  equation asked of $\kc k_{\kc H}$, and
  $\ante(\famU{n+1}, d) = \Tr_{n+1} \cdot d$
  (\isn{rga.stw\_Ante\_kH}, \isn{rga.stw\_Ante\_kT}). The two rules
  asked of $\kc k_{\kc T}$ therefore have equal premise and
  conclusion, and the side formula is not used.
\item \emph{The checked table.} $E_n \subseteq E_{n+1}$, and the
  constants of $\mathcal S_{n+1}$ are the members of $E_n$
  (\cref{lem:fam-list}(2)). The index readings and the case
  distinction are the facts of finite tables over a list of codes
  (\isn{rga.c3x\_fin\_ix\_mem}, \isn{rga.c3x\_fin\_ix\_ar},
  \isn{rga.c3x\_fin\_ix\_tm}, \isn{rga.c3x\_fin\_ixN\_inv}).
\item \emph{The template identity.} For the two specifications of a
  rank $j \le n$ the identity is the instance at the truth term
  $\Tr_j$ of one lemma about the antecedent codes
  $A^{\kc U}$ and $A^{\kc H}$ at an arbitrary closed truth term that
  is well-formed over a table (\isn{c3x\_trc.c3x\_NA\_spT}); that
  lemma is cited.
\end{itemize}
The remaining assumptions are immediate: the two constants belong to $E_{n+1}$ and have arities 1 and 2, the prefixes are empty, $E_n \subseteq E_{n+1}$ and the codes of the list $\mathcal S_n$ are $E_n$ (\isn{rga.stw\_S\_k}), and the bound-list assumptions hold because the bound list is empty.

\medskip
In this instance the two constants of the largest rank, $\famU{n+1}$
and $\famH{n+1}$, serve the fold as $\kc k_{\kc T}$ and
$\kc k_{\kc H}$, and they are not among the constants of the checked
table: the fold carried out in the host at $\Tn{n+1}$ is about coded
proofs of the host at $\Tn n$.

\subsubsection{The arms of rules (I) and (E), and their two premises}
\label{app:fam-arms}

The detector list of the host at the checked table has two detectors
beyond those of (K3): a detector for rule (I) and a detector for rule
(E) at the constants of the checked table. Their arms are proved in
the kit under three premises about the list of specifications. Fix
an instance of the kit, and write $\vdash$ for derivability in its
host and $\Tr_{\mathcal S}$ for its truth term.

\begin{defi}[The premises (SC), (IN), (CO);
\isn{c3x\_trc.c3x\_riSC\_def}, \isn{c3x\_trc.c3x\_riIN\_def},
\isn{c3x\_trc.c3x\_riCO\_def}]
\label{def:fam-prem}
Each premise quantifies over a context $\Gamma$ that is well-formed in the extended language, a specification
$(\kc k, a, \kc u, A, S, R)$ of the list and terms $\vec w$ with
$\Gamma \vdash w_i\NN$; (IN) and (CO) also quantify over a term $d$
with $\Gamma \vdash d\NN$.
\begin{itemize}
\item[(SC)] $\Gamma$ derives every side conjunct of $S(\vec w)$.
\item[(IN)] If $\Gamma \vdash d = \fampt{0}{A(\vec w)}{1}$, $\Gamma$
  derives the side conjuncts, and
  $\Gamma \vdash \ante(\kc u, R(\vec w, d))$, then
  $\Gamma \vdash \Tr_{\mathcal S} \cdot d$.
\item[(CO)] If $\Gamma \vdash d = \fampt{0}{A(\vec w)}{1}$, $\Gamma$
  derives the side conjuncts, and
  $\Gamma \vdash \Tr_{\mathcal S} \cdot d$, then
  $\Gamma \vdash \ante(\kc u, R(\vec w, d))$.
\end{itemize}
\end{defi}

All three premises are classical statements: admissible rules of the
host. (IN) and (CO) say that the antecedent of the rule-implication
of the value clause and the truth, for the truth term of the fold,
of the antecedent code are interderivable in every context. (CO) is
equivalent to its restriction to each single specification
(\isn{c3x\_trc.c3x\_riCO\_split}).

\begin{prop}[The two arms; \isn{c3x\_fkS.c3x\_snd\_sriI},
\isn{c3x\_fkS.c3x\_snd\_sriE}]
\label{prop:fam-arms}
\vp{classical; admissible rules of the host of the kit}
In an instance of the kit, at a detector table whose accepted
conclusions pass the decider of the language of all constants:
\begin{enumerate}
\item under (SC) and (IN), the detector of rule (I) has an arm;
\item under (CO), and if the constants of the list are pairwise
  distinct, the detector of rule (E) has an arm.
\end{enumerate}
\end{prop}

\paragraph{Proof.}
Both arms begin in the same way. Let the detector fire at a node $k$
of an accepted coded proof whose earlier nodes are true. By the frame
of an arm (\isn{c3x\_fk.c3x\_nd\_intro\_pad}), a part of the fold
that is cited, it suffices to derive the truth of the conclusion of
$k$ under a coded substitution $z$, in a context that contains: $z$
is a number, the guard accepts $z$, $z$ closes the node, and the
hypotheses of $k$ are true under $z$. Both arms then use one lemma
about a coded rule-implication, the \emph{front}
(\isn{c3x\_fk0.c3x\_ri\_front}), also cited. Let $C$ be the code of
a rule-implication $\ri{\kc k}{\vec t}{b}$ that passes the detector's
test. The front gives a specification
$\mathit{sp} = (\kc k, a, \kc u, A, S, R)$ of the list for the
constant of $C$, obtained by the case distinction along the list of
the checked table; the form of the image of $C$ under $z$ as the
application of the constant's code to the images $q_1, \ldots, q_a$
of the slot codes and the image $q$ of the code of $b$; and, for
numbers $\vec w$ such that $q_i$ has the value $w_i$, the
\emph{antecedent transfer}: with $d = \fampt{0}{A(\vec w)}{1}$,
\[
  \Tr_{\mathcal S} \cdot d
  \quad\text{and}\quad
  \text{``the image under $z$ of the code of
        $\ante(\kc k, \vec t\,)$ is true''}
\]
are interderivable. The transfer rests on the template identity and
on the congruence of the kit: the code of the antecedent that the
detector reads from the index is the template at the slot codes, and
$A(\vec w)$ is the template at the numerals of the values.

\emph{The arm of rule (I).} The node $k$ concludes
$\Gamma_k \vdash \ri{\kc k}{\vec t}{b}$ and cites a node $m$ with the
conclusion $b$ and the context $\ante(\kc k, \vec t\,), \Gamma_k$,
and, for each slot, a node with the conclusion $t_i\NN$ and the
context $\Gamma_k$; the judgment $t_i\NN$ is the equation
$t_i = t_i$.
\begin{enumerate}
\item \emph{Slot values.} The cited slot nodes are true and have the
  context of $k$, so the code of $t_i = t_i$ is true under $z$. The
  law of the kit for a true equation (\isn{kx\_I\_eq}, an assumption of \isn{c3x\_fk}) gives a number
  $w_i$ such that $q_i$ has the value $w_i$. The law is in
  continuation form: the remaining derivation is carried out in an
  extension of the context that contains $w_i\NN$ and the value
  point.
\item \emph{The side conjuncts} hold by (SC).
\item \emph{The rule-implication of the value clause.} With
  $d = \fampt{0}{A(\vec w)}{1}$, the rule-implication
  $\ri{\kc u}{R(\vec w, d)}{\Tr_{\mathcal S} \cdot \fampt{0}{q}{1}}$
  is introduced by rule (I) of the host at $\kc u$ (the bound
  premises of rule (I) are empty at the family). The slot premises
  hold because $\vec w$ and $d$ are numbers. Under the antecedent
  $\ante(\kc u, R(\vec w, d))$, premise (IN) gives
  $\Tr_{\mathcal S} \cdot d$; the antecedent transfer gives that the
  image of the code of $\ante(\kc k, \vec t\,)$ is true; the
  hypotheses of the cited node $m$ are this antecedent and the
  hypotheses of $k$, so they are all true under $z$; and the truth of
  the node $m$, by rule (E) at $\kc k_{\kc H}$, gives that the image
  $q$ of the code of $b$ is true.
\item \emph{The value clause.} The head point of the image of the
  constant with its slots holds by the head clauses. With steps~1
  to~3, the value clause of $\mathit{sp}$ is satisfied, and its
  introduction (\isn{c3x\_trcC.c3x\_T\_riN}) gives that the image of
  $C$ is true.
\end{enumerate}

\emph{The arm of rule (E).} The node $k$ concludes
$\Gamma_k \vdash b$ and cites two nodes with the context $\Gamma_k$:
one with the conclusion $\ri{\kc k}{\vec t}{b}$, with the code $C$,
and one with the conclusion $\ante(\kc k, \vec t\,)$.
\begin{enumerate}
\item Both cited nodes are true, so the image of $C$ under $z$ and
  the image of the code of the antecedent are true.
\item \emph{Elimination of the value clause.} The image of $C$ is an
  application whose function part has the head ``$\kc k$ with the
  slot codes $\vec q\,$''. The elimination of the value clause at
  such a point (\isn{c3x\_trcC.c3x\_I\_ri\_pt\_dist}) gives numbers
  $\vec w$ with the values of the slots, the point
  $d = \fampt{0}{A(\vec w)}{1}$, and the rule-implication
  $\ri{\kc u}{R(\vec w, d)}{\Tr_{\mathcal S} \cdot \fampt{0}{q}{1}}$.
  The elimination inspects the disjunction $\Phi_{\mathcal S}$ and
  uses that no other clause holds at this point; the distinctness
  of the constants of the list is used at this step.
\item The antecedent transfer, in the other direction, gives
  $\Tr_{\mathcal S} \cdot d$ from the truth of the image of the code
  of the antecedent. Premise (CO) gives
  $\ante(\kc u, R(\vec w, d))$.
\item Rule (E) of the host at $\kc u$ gives
  $\Tr_{\mathcal S} \cdot \fampt{0}{q}{1}$: the image of the code of
  $b$ is true.
\end{enumerate}
In both arms the passage between a formula about codes derived in
\rga and the host context, and the choice of fresh variables for the
existential witnesses, are bookkeeping.

\medskip
So the arm of rule (I) uses (SC) and (IN), inside an application of
rule (I) of the host, and the arm of rule (E) uses (CO), before an
application of rule (E) of the host. The reason is visible in the
value clause: the truth of a coded rule-implication at $\kc k$ is a
rule-implication of the host whose antecedent is
$\ante(\kc u, R(\vec w, d))$, while the nodes of the coded proof
speak of the truth of the code of $\ante(\kc k, \vec t\,)$. To
introduce the host's rule-implication, the fold passes from the
antecedent at $\kc u$ to the truth of the antecedent code (IN). To
eliminate the host's rule-implication, the fold passes from the truth
of the antecedent code to the antecedent at $\kc u$ (CO).

\begin{prop}[The step in a kit; \isn{c3x\_fkU.c3x\_ConL\_gen}]
\label{prop:fam-gen}
\vp{classical; an admissible rule of the host of the kit}
Let an instance of the kit be given at the guard and the index of
(K1) for the language of all constants, with $s(d) \equiv d\NN$ and
with pairwise distinct constants in the list. Under (SC), (IN) and
(CO), the host of the kit derives, from no hypothesis,
$\forall p.\ \neg\,\mathrm{Chk}(p, \famq{0 = 1})$ for the checker of
the host at the checked table.
\end{prop}

\paragraph{Proof.}
By (K2). The guard holds at the empty substitution, a fact of \rga
(\isn{rga.fki\_GzU\_id}). Every detector of the list has an arm, by \isn{c3x\_fkU.c3x\_snd\_hostL}: it collects the arms of (K3) with the arms of the detectors of rules (I) and (E) of \cref{prop:fam-arms}, from (SC), (IN), (CO), the distinctness of the constants and the side condition \isn{c3x\_fk0.c3x\_STD\_of\_N}.

\subsubsection{The premise (IN): inclusion of truth terms}
\label{app:fam-incl}

Two lists of specifications over one host are considered:
$\famSa$ with the truth term $\famTa$ and $\famSb$ with the truth
term $\famTb$, such that every member of $\famSa$ is a member of
$\famSb$ (\isn{c3x\_pair}, by \isn{sgf\_host.c3x\_pair\_sub}; the
locale admits a more general relation between the members, which the
family does not use). Both truth terms are terms of the language of
one table, and both are closed.

The proofs of this subsection and the next use the fixed-point rule
of the host in the following form, which is cited.

\medskip
\noindent\textbf{Cited: ground induction on a generated truth term}
(\isn{c3x\_tr.c3x\_tr\_ind}).
\vp{classical; an admissible rule of the host}
\emph{Let $\Gamma$ be a context and
$c$ a term with a distinguished variable, both well-formed in the
extended language. If $\Gamma \vdash \Tr_{\mathcal S} \cdot x$,
$\Gamma \vdash x\NN$, and for every well-formed extension $\Delta$ of
$\Gamma$ and term $z$ with $\Delta \vdash z\NN$ the body
$\Phi_{\mathcal S}$ at the point $z$ with $\lambda c$ in the place of
the fixed point gives $\Delta \vdash c[z]$, then
$\Gamma \vdash c[x]$.}

\medskip
The motive $c$ is an arbitrary term of the extended language: it may
contain truth terms and rule-implications. The third hypothesis is
called the \emph{closure} of the motive under the body.

\begin{lem}[Inclusion; \isn{c3x\_pair.c3x\_incl}]
\label{lem:fam-incl}
\vp{classical; an admissible rule of the host}
At every context: if
$\Gamma \vdash \famTa \cdot j$ and $\Gamma \vdash j\NN$, then
$\Gamma \vdash \famTb \cdot j$.
\end{lem}

\paragraph{Proof.}
By ground induction on $\famTa$ with the motive
$\famTb \cdot x$. The induction is run in the context of the two
hypotheses $\famTa \cdot j$ and $j\NN$, which is well-formed, and its
result is cut into $\Gamma$; in this way no condition on $\Gamma$ is
used. For the closure, let $\Phi_{\famSa}$ hold at $z$ with
$\lambda x.\,\famTb \cdot x$ in the place of the fixed point. The
body is positive in the fixed point, so the applications of
$\lambda x.\,\famTb \cdot x$ may be replaced by applications of
$\famTb$ (\isn{sri\_host.sgf\_pos\_replaceB}); then one of the
clauses of $\Phi_{\famSa}$ holds at $z$ with $\famTb$ in the place of
the fixed point. Each clause of $\Phi_{\famSa}$ is a clause of
$\Phi_{\famSb}$: the 22 clauses of $\Phi$ are common, and the head
and value clauses of a member of $\famSa$ are clauses of the same
specification as a member of $\famSb$
(\isn{c3x\_pair.c3x\_VI\_map} for the value clause). Folding
$\famTb$ at this clause gives $\famTb \cdot z$.

\medskip
At the family, for $j \le n$, the pair $\mathcal S_j$, $\mathcal
S_{n+1}$ over the host at $\Tn{n+1}$ is such a pair by
\cref{lem:fam-list}(3), and the lemma reads: if $\Gamma
\hst{\Tn{n+1}} \Tr_j \cdot d$ and $d$ is a number, then $\Gamma
\hst{\Tn{n+1}} \Tr_{n+1} \cdot d$. Since
$\ante(\famU j, d) = \Tr_j \cdot d$, the rule just stated is premise (IN) at the two
specifications of rank $j$. The inclusion holds at every point; the
hypothesis of (IN) about the form of $d$ is not used.

\subsubsection{The premise (CO): the guarded transfer}
\label{app:fam-transfer}

The converse of \cref{lem:fam-incl} is not available in this form:
$\famTb$ has clauses for constants that $\famTa$ does not know. The
converse holds at the points whose code a \emph{guard} accepts, where
the guard is a syntactic test for the language of the constants of
$\famSa$. The result is the textbook fact that a truth predicate for
a richer language, restricted to the sentences of a poorer language,
agrees with the truth predicate of the poorer language. Its proof
here is an induction on the truth term of the richer language inside
one host.

\paragraph{The frame.}
The transfer is proved for the pair $\famSa$, $\famSb$ of
\S\ref{app:fam-incl} together with the following data
(\isn{c3x\_cnvG}).
\begin{itemize}
\item A \emph{guard}: a term $G(c)$ of \rga in a code $c$, a number
  when $c$ is. The guard \emph{accepts} $c$ in a context that derives
  $G(c) \ne 0$ and \emph{rejects} $c$ in a context that derives
  $G(c) = 0$. The guard satisfies the \emph{gate laws}, which are
  derivations of \rga (\isn{cvg\_gates}): if the guard accepts the
  code of an application, a successor, an equation, a negation or a
  $\lambda$-term, then the guard accepts the codes of the immediate
  parts; if the guard accepts the code of $a \vee b$, then the guard
  accepts the code of $a$, and the guard accepts the code of $b$ or
  the formula $X(a)$ holds, for a second parameter $X$, the
  \emph{slot}; if the guard accepts two codes, then the guard accepts
  the code of the $\beta$-reduct built from them, and likewise for
  the reduct of the recursor; the guard accepts the code of every
  numeral.
\item For the slot: if $a$ is a number and $X(a)$ holds, then
  $\famTa \cdot \fampt{0}{a}{1}$ (\isn{cvg\_Xin}).
\item For every specification of $\famSb$: the specification is a
  member of $\famSa$, or its constant is not a constant of $\famSa$
  and \rga derives that the guard rejects the code of the constant
  (\isn{cvg\_hi}).
\end{itemize}
The \emph{head-result reading} $\famHR(r)$ is a formula of \rga
which says that $r$ codes a head all of whose parts the guard
accepts: the head of a $\lambda$-term with an accepted body, one of
the heads of the recursor with accepted parts, the head of the
quantifier combinator, or the head of a constant of $\famSa$ with at
most as many collected slots as its arity, all accepted
(\isn{cvg\_gates.cvg\_HR}, at the list \isn{c3x\_cnvG.cvg\_ks}).

\begin{defi}[The motive; \isn{c3x\_cnvG.cvg3\_def},
\isn{c3x\_cnvG.cvgM\_def}]
\label{def:fam-motive}
At a point $p = \fampt{g}{c}{r}$ the motive is
\[
  \famM(p) \;\equiv\;
  G(c) = 0 \ \ \vee\ \
  \bigl(\, \famTa \cdot p \ \wedge\
         (\, g \ne 1 \ \vee\ \famHR(r) \,) \,\bigr) ,
\]
with $g$, $c$ and $r$ read off $p$ by the projections of the coding.
\end{defi}

In words: the guard rejects the code; or the point is true for
$\famTa$ and, if the point is a head point, its head is one that the
guard accepts. The motive is not a term of \rga: it contains
$\famTa$, whose value clauses contain rule-implications. The
disjunction and conjunction are the connectives of \rga, and the left
disjunct is an equation between numbers, which \rga decides. No truth
atom is decided anywhere in this subsection.

\begin{lem}[Introduction and use of the motive;
\isn{c3x\_cnvG.cvg\_introV}, \isn{c3x\_cnvG.cvg\_introH},
\isn{c3x\_cnvG.cvg\_use}, \isn{c3x\_cnvG.cvg\_useHR}]
\label{lem:fam-motive}
\vp{classical; admissible rules of the host}
Let $c$ and $r$ be numbers in the
context.
\begin{enumerate}
\item \emph{Introduction.} Let the context be well-formed. If
  $\famTa \cdot \fampt{0}{c}{r}$ is derivable in every well-formed
  extension that derives $G(c) \ne 0$, then
  $\famM(\fampt{0}{c}{r})$. If $\famTa \cdot \fampt{1}{c}{r}$ and
  $\famHR(r)$ are derivable in every such extension, then
  $\famM(\fampt{1}{c}{r})$.
\item \emph{Use.} From $\famM(\fampt{g}{c}{r})$ and $G(c) \ne 0$
  infer $\famTa \cdot \fampt{g}{c}{r}$, and for $g = 1$ also
  $\famHR(r)$. No condition on the context is used.
\end{enumerate}
\end{lem}

\paragraph{Proof.}
1. $G(c)$ is a number, so \rga decides the equation $G(c) = 0$, and
the host argues by cases on it (\isn{c3x\_tr.c3x\_dec}). If
$G(c) = 0$, the left disjunct of the motive holds. Otherwise the
hypothesis gives the right disjunct; at a value point the conjunct
$g \ne 1$ holds because $g = 0$. 2. The left disjunct is refuted by
$G(c) \ne 0$, so the right disjunct holds; its first conjunct is the
truth atom, and at a head point $g \ne 1$ is refuted, which leaves
$\famHR(r)$. In both parts the passage between the point $p$ and its
three components is a fact of the coding and is bookkeeping.

\begin{lem}[Closure of the motive; \isn{c3x\_cnvG.cvg\_closure},
\isn{c3x\_cnvG.cvg\_old}, \isn{c3x\_cnvG.cvg\_ext}]
\label{lem:fam-closure}
\vp{classical; an admissible rule of the host}
In a well-formed context, if
$\Phi_{\famSb}$ holds at a point $z$ with $\lambda x.\,\famM(x)$ in
the place of the fixed point, then $\famM(z)$.
\end{lem}

\paragraph{Proof.}
The body is a disjunction of the 22 clauses of $\Phi$ and the clauses
of the members of $\famSb$; the disjunction is eliminated and each
clause is treated by a \emph{cell}. Every cell has the same four
steps. (a) The clause is inverted: it gives the form of the point
$z$, numbers for its existential witnesses, and the motive at the
\emph{sub-points} to which the clause refers through the fixed point.
(b) The motive at $z$ is introduced by
\cref{lem:fam-motive}(1), which leaves the case that the guard
accepts the code of $z$. (c) The gate laws pass the acceptance from
the code of $z$ to the codes of the sub-points, and
\cref{lem:fam-motive}(2) turns the motive at each sub-point into the
truth atom of $\famTa$ there. (d) The same clause of
$\Phi_{\famSa}$, at the same witnesses, is folded, which gives
$\famTa \cdot z$.

\emph{A cell of $\Phi$: the right disjunct.} The clause says: $z =
\fampt{0}{c}{1}$, where $c$ is the code of a disjunction built from
codes $a$ and $b$, and the fixed point holds at $\fampt{0}{b}{1}$.
After (a) and (b), the context derives $G(c) \ne 0$ and
$\famM(\fampt{0}{b}{1})$. The gate law for a disjunction gives
$G(b) \ne 0$ or $X(a)$, and the host argues by cases. If
$G(b) \ne 0$, the use of the motive gives
$\famTa \cdot \fampt{0}{b}{1}$, and the same clause of $\Phi$ folds
to $\famTa \cdot \fampt{0}{c}{1}$. If $X(a)$, the assumption on the
slot gives $\famTa \cdot \fampt{0}{a}{1}$, and the clause of $\Phi$
for a true left disjunct folds to the same point
(\isn{c3x\_cnvG.cvg\_clV8}).

\emph{The other cells of $\Phi$.} The 22 cells are written one by
one in the mechanization, because the chains of gate laws differ.
Four kinds of cells differ from the scheme in more than the gate law.
The two cells for a $\beta$-step, at a head point and at a value
point, refer to the head point of the function part, with a head
that codes a $\lambda$-term, and to a sub-point at the code of the
reduct. The guard's acceptance of the body of the $\lambda$-term is
not obtained from the code of $z$; it is read off the conjunct
$\famHR$ of the motive at the head point of the function part, and
the gate law for a $\beta$-reduct then gives the acceptance of the
reduct. The conjunct $\famHR$ of the motive serves this purpose.
The cell for a false disjunction refutes the slot case by the
determinacy of $\famTa$. The cell for a true universal statement
folds the universal clause of $\famTa$ from its instances. The
cells at the recursor follow the $\beta$-cells.

\emph{The cells of a specification of $\famSb$ that is a member of
$\famSa$} (\isn{c3x\_cnvG.cvg\_HI0\_rel},
\isn{c3x\_cnvG.cvg\_HIp\_rel}, \isn{c3x\_cnvG.cvg\_VI\_rel}). The
head clauses follow the scheme; the guard's acceptance of the slots
collected so far comes from $\famHR$ at the head sub-point, and the
acceptance of the new slot from the gate law for an application. In
the value clause, conjuncts (i) to (iv) of
Definition~\ref{def:fam-spec} are treated by the scheme: the head
point and the slot points are sub-points, and the side conjuncts do
not mention the fixed point. Conjunct (v) is a rule-implication
whose consequent is the motive at $m = \fampt{0}{b}{1}$:
\[
  \ri{\kc u}{R(\vec w, d)}{\famM(m)} .
\]
The slot list does not mention the fixed point. The consequent is
replaced under the rule-implication
(\isn{c3x\_trcG.c3x\_F\_move}, by the admissible rule
\isn{sri\_host.sgf\_posrep\_riB}): in the context extended by the
antecedent $\ante(\kc u, R(\vec w, d))$, the motive at $m$ gives
$\famTa \cdot m$ by \cref{lem:fam-motive}(2), because the guard
accepts $b$ by the gate law for the application $\famapp(t, b)$.
The result is the rule-implication
$\ri{\kc u}{R(\vec w, d)}{\famTa \cdot m}$, which is conjunct (v) of
the same value clause for $\famTa$. The antecedent of the
rule-implication is not touched.

\emph{The cells of a specification of $\famSb$ whose constant is not
a constant of $\famSa$} (\isn{c3x\_cnvG.cvg\_HI0\_unr},
\isn{c3x\_cnvG.cvg\_HIp\_unr}, \isn{c3x\_cnvG.cvg\_VI\_unr}). No
clause of $\famTa$ can be folded, and the cells show that the case
``the guard accepts the code of $z$'' is contradictory. For the head
clause with no slot, the code of $z$ is the code of the constant,
which the guard rejects. For the other clauses, the gate laws pass
the acceptance to a head sub-point whose head is ``the constant with
some slots''; the motive there gives the reading $\famHR$ of this
head; and $\famHR$ lists heads of constants of $\famSa$ only, so the
reading is refuted (\isn{c3x\_cnvG.cvgH\_HR\_HFne}).

\begin{prop}[The guarded transfer; \isn{c3x\_cnvG.cvg\_motive},
\isn{c3x\_cnvG.cvg\_transfer}]
\label{prop:fam-transfer}
\vp{classical; an admissible rule of the host}
At every context $\Gamma$: let $g$,
$c$ and $r$ be numbers in $\Gamma$. If
$\Gamma \vdash \famTb \cdot \fampt{g}{c}{r}$ and
$\Gamma \vdash G(c) \ne 0$, then
$\Gamma \vdash \famTa \cdot \fampt{g}{c}{r}$.
\end{prop}

\paragraph{Proof.}
First, $\Gamma \vdash \famTb \cdot j$ and $\Gamma \vdash j\NN$ imply
$\Gamma \vdash \famM(j)$, by ground induction on $\famTb$ at the
motive $\famM$, whose closure is \cref{lem:fam-closure}. As in the
proof of \cref{lem:fam-incl}, the induction is run in the context of
its two hypotheses and cut into $\Gamma$. At $j = \fampt{g}{c}{r}$
the use of the motive (\cref{lem:fam-motive}(2)) gives the claim.

\medskip
The transfer relates two truth terms inside one host. Both
hypotheses and the conclusion are judgments of the same host, and
the guard's acceptance is a derived judgment of that host. The
statement is not a conservation statement between two hosts.

\paragraph{The frame at the family.}
For $j \le n$ the frame is instantiated over the host at $\Tn{n+1}$
with $\famSa = \mathcal S_j$, $\famSb = \mathcal S_{n+1}$, the slot
$X(a) \equiv (0 = S\,0)$, and the guard $G_j$ that decides whether a
code is the code of a term well-formed in the language extended by
the constants of rank below $j$ (\isn{sgf\_host.cvg\_cnvG\_finS};
the guard is the decider \isn{rga.iWftX} at the membership index of
the list of the codes $10, \ldots, 9 + 2j$). The gate laws hold for
the decider at every membership index (\isn{rga.cvg\_gates\_X};
cited). The assumption on the slot holds because $0 = S\,0$ is
refutable. For the third assumption, a member of
$\mathcal S_{n+1}$ that is not a member of $\mathcal S_j$ has a
constant that is not a constant of $\mathcal S_j$, by the
distinctness of the constants of $\mathcal S_{n+1}$
(\cref{lem:fam-list}(2)), and the decider rejects the code of a
constant outside its list (\isn{rga.hrx\_Ck\_rej}).

\begin{lem}[Premise (CO) at a specification of the family;
\isn{c3x\_cnvG.cvg\_riCOsp}, \isn{c3x\_trcCG.cvg\_riCOsp\_spT}]
\label{lem:fam-co}
\vp{classical}
In the host at $\Tn{n+1}$ with the list $\mathcal S_{n+1}$, premise
(CO) holds at the two specifications of every rank $j \le n$.
\end{lem}

\paragraph{Proof.}
Let $\vec w$ be numbers, $d = \fampt{0}{A(\vec w)}{1}$ and
$\Gamma \vdash \Tr_{n+1} \cdot d$, where $A$ is $A^{\kc U}_j$ or
$A^{\kc H}_j$. The antecedent code $A(\vec w)$ is a number. The
guard $G_j$ accepts $A(\vec w)$
(\isn{rga.c3x\_AUg\_acc}, \isn{rga.c3x\_AUHg\_acc}):
$\Tr_j$ is well-formed in the language of the guard by
\cref{lem:fam-list}(4), so the guard accepts the code numerals
$\famq{\Tr_j}$ and $\famq{\famHyp{j}(x_0, x_1)}$
(\isn{rga.hrx\_fin\_acc}); the code $A^{\kc U}_j(w)$ is the
application of the first code numeral to the code of a numeral, and
$A^{\kc H}_j(w_1, w_2)$ is obtained from the second code numeral by
two coded substitutions of codes of numerals, and the gate laws for
these two constructions give the acceptance. By
\cref{prop:fam-transfer} at the tag $0$, the code $A(\vec w)$ and
the result $1$, $\Gamma \vdash \Tr_j \cdot d$. The specification
places its rule-implication at $\famU j$ with the slot list $d$, and
$\ante(\famU j, d) = \Tr_j \cdot d$. So
$\Gamma \vdash \ante(\famU j, d)$, which is the conclusion of (CO).
The passage between $d$ and the point $\fampt{0}{A(\vec w)}{1}$
along the derived equation is bookkeeping.

\subsubsection{The step: part~1}
\label{app:fam-step}

\noindent\textbf{\Cref{thm:family}, part~1}
(\isn{rga.stw\_step}).
\vp{derived, in the host at $\Tn{n+1}$, for each $n$}
\emph{For every $n$, $\emptyset \hst{\Tn{n+1}} \Sn n$.}

\paragraph{Proof.}
Fix $n$. By \cref{lem:fam-kit} the host at $\Tn{n+1}$, the list
$\mathcal S_{n+1}$ and the checked table $E_n$ form an instance of
the kit, with the side formula $s(d) \equiv d\NN$. The constants of
$\mathcal S_{n+1}$ are pairwise distinct (\cref{lem:fam-list}(2)).
The three premises of \cref{prop:fam-gen} hold:
\begin{itemize}
\item[(SC)] holds because no specification of the family has a side
  conjunct.
\item[(IN)] A specification of $\mathcal S_{n+1}$ is one of the two
  specifications of a rank $j \le n$ (\cref{lem:fam-list}(1)), and at
  these (IN) is \cref{lem:fam-incl} at the pair $\mathcal S_j$,
  $\mathcal S_{n+1}$, as noted after that lemma.
\item[(CO)] is \cref{lem:fam-co} at each specification.
\end{itemize}
\Cref{prop:fam-gen} gives
$\emptyset \hst{\Tn{n+1}} \forall p.\ \neg\,\mathrm{Chk}(p,
\famq{0 = 1})$ for the checker of the host at the checked table. The
checked table is $E_n$ with the indices of the list of codes
$10, \ldots, 11 + 2n$, so this checker is $\famChk n$ and the
sentence is $\Sn n$.

\medskip
The derivation in the host at $\Tn{n+1}$ uses rule-implications at
these places: at $\famH{n+1}$ in the truth of a node, in every arm;
at $\famU{n+1}$ in the arm of the fixed-point detector, cited in
(K3); at the constants $\famU j$, $j \le n$, in the two arms of
\cref{prop:fam-arms} and in the value cells of
\cref{lem:fam-closure}. The fixed-point rule of the host is used for
the ground inductions on $\Tr_j$ and on $\Tr_{n+1}$, at motives that
contain truth terms and rule-implications.

\begin{cor}[The sentence and its classical reading;
\isn{rga.stw\_pair}, \isn{rga.stw\_ConL\_faithful},
\isn{rga.stw\_consistent\_via\_ConL}]
\label{cor:fam-pair}
For every $n$:
\begin{enumerate}
\item \vp{derived, in the host at $\Tn{n+1}$; classical}
  $\emptyset \hst{\Tn{n+1}} \Sn n$ and
  $\emptyset \nhst{\Tn n} \Sn n$, for one and the same term $\Sn n$;
\item \vp{classical} the consistency of the host at $\Tn n$ follows
  from the derivation of $\Sn n$, the faithfulness of $\famChk n$ and
  the consistency of the host at $\Tn{n+1}$.
\end{enumerate}
\end{cor}

\paragraph{Proof.}
1. Parts~1 and~2 of the theorem; the mechanized statement binds the
checker term once and states both facts about it. 2. Suppose a proof
list $P$ proves $0 = 1$ from no hypothesis in the host at $\Tn n$.
By part~4, \rga derives $\famChk n(\famq P, \famq{0 = 1})$. In \rga,
instantiating the hypothesis $\Sn n$ at $\famq P$ gives the negation
of this formula, so $\Sn n \vdash 0 = 1$ in \rga, hence in \iga and,
by \cref{thm:empty} (\S\ref{app:s4-empty}), in the host at $\Tn{n+1}$. A cut with part~1
gives $\emptyset \hst{\Tn{n+1}} 0 = 1$, contrary to part~4. Part~2
of the corollary adds no fact to part~4 of the theorem; its content
is the route, which passes through the sentence $\Sn n$ and uses the
soundness of the host at $\Tn{n+1}$ only.

\paragraph{The first members.}
The host at $\Tn 0$ has the same step relation as the host at the
truth-constant table $\Ttr$ of \S\ref{sec:conIGA}, because the two
tables include each other in the sense of \cref{lem:fam-inc}
(\isn{rga.stw\_host\_0\_eq}); the mechanization checks that the
statements at $n = 0$ coincide with the statements proved for
$\Ttr$ before the family was built (\isn{rga.stw\_step\_0},
\isn{rga.stw\_goedel2\_0}). The sentence $\Sn 0$ is the consistency
sentence of the checker of the host at $\Tn 0$. It is not the
sentence $\ConIGA$ of \cref{thm:conIGA}, which is the consistency
sentence of \iga's checker; \iga is the host at the empty table, and
the family does not contain that table.

\subsubsection{The union table}
\label{app:fam-union}

Let $E_\infty$ be the set of all codes from $10$ on
(\isn{rga.stuE\_def}), that is, the set of all constants $\famU j$
and $\famH j$, and $T_\infty = (E_\infty, \ar, \lv, \ante)$ with the
three functions of Definition~\ref{def:fam-family}. Since these
functions do not depend on $n$, a constant has the same arity, rank
and antecedent in $T_\infty$ and in every $\Tn n$ that contains the
constant.

\begin{prop}[The union table; \isn{rga.stu\_E\_Union},
\isn{rga.stu\_tab\_lv}, \isn{rga.stu\_tab}, \isn{rga.stu\_sound},
\isn{rga.stu\_consistent}, \isn{rga.stu\_incl},
\isn{rga.stu\_incl\_entails}, \isn{rga.stu\_step},
\isn{rga.stu\_pair}]
\label{prop:fam-union}
The following statements hold.
\begin{enumerate}
\item \vp{classical} $E_\infty = \bigcup_n E_n$, and $E_\infty$ is
  infinite.
\item \vp{classical} $T_\infty$ is a table without self-mention over
  the numeral package.
\item \vp{classical} The host at $T_\infty$ is sound for its
  certificate evaluation, and $\emptyset \nhst{T_\infty} 0 = 1$.
\item \vp{classical} For every $n$, every step of the host at
  $\Tn n$ is a step of the host at $T_\infty$, and
  $\Gamma \hst{\Tn n} c$ implies $\Gamma \hst{T_\infty} c$.
\item \vp{derived, in the host at $T_\infty$, for each $n$}
  $\emptyset \hst{T_\infty} \Sn n$.
\item \vp{classical} For every $n$,
  $\emptyset \hst{T_\infty} \Sn n$ and
  $\emptyset \nhst{\Tn n} \Sn n$.
\end{enumerate}
\end{prop}

\paragraph{Proof.}
1. A code $k \ge 10$ lies in $E_n$ for
$n = \lfloor (k - 10)/2 \rfloor$; no bound on the codes holds, so the
set is infinite (\isn{rga.stu\_E\_infinite}).

2. The proof of \cref{lem:fam-tab} is repeated with $E_\infty$ in the
place of $E_n$: its four conditions were checked constant by
constant, from \cref{lem:fam-list}(4) and~(5) and the monotonicity
of well-formedness in the set of constants. The mechanized proof is
this repetition and not an appeal to the tables $\Tn n$; a test on
the dependencies of \isn{rga.stu\_tab\_lv} checks that
\isn{rga.stw\_tab\_lv} is absent. The accessibility condition holds
by its third alternative at every constant and numeral slots
(\isn{rga.stu\_acc\_scan}).

3. \Cref{thm:sound} is stated at every table over a valued order
package; no finiteness of the set of constants is used
(\isn{rga.sgf\_sound}, \isn{sgf\_hostv.sgf\_consistent}).

4. \Cref{lem:fam-inc} at the tables $\Tn n$ and $T_\infty$
(\isn{rga.stu\_incl\_tab}).

5. Part~4 applied to part~1 of \cref{thm:family}: the judgment
$\emptyset \hst{\Tn{n+1}} \Sn n$ is a judgment of the host at
$T_\infty$. The mechanization checks that the statement of
\isn{rga.stu\_step} is the statement of \isn{rga.stw\_step} with the
table replaced, and that no soundness or consistency fact occurs
among the dependencies of \isn{rga.stu\_step}.

6. Part~5 and part~2 of \cref{thm:family}.

\medskip
In parts~5 and~6 the number $n$ is quantified in HOL. For each $n$
there is one derivation in the host at $T_\infty$, obtained from the
derivation in the host at $\Tn{n+1}$ by the inclusion, and nothing in
the host at $T_\infty$ quantifies over $n$.

\subsubsection{What is not shown}
\label{app:fam-not}

\begin{itemize}
\item \emph{No statement inside a host about all $n$.}
  \Cref{thm:family} and \cref{prop:fam-union} are theorems of HOL
  with $n$ quantified in HOL. Part~1 is a derivation in a different
  host for each $n$; there is no induction on $n$ inside a host, and
  no sentence of a host that says ``for all $n$''.
\item \emph{One sentence per member.} Part~2 concerns the sentence
  $\Sn n$, the consistency sentence of this checker at these
  indices, and derivability from no hypothesis. Other indices that
  satisfy the index interface are covered by part~3 of the appendix
  statement of \cref{thm:g2} (\isn{sri\_tab\_rev.hgt\_goedel2\_ix});
  the theorem is not a statement about every sentence that expresses
  the consistency of the host at $\Tn n$.
\item \emph{No further relation between members.} The members of the
  family are compared through the sentences $\Sn n$ and the
  inclusions of part~3 only. \Cref{prop:fam-transfer} relates two
  truth terms in one host at codes that a guard accepts; it is not a
  statement that the host at $\Tn{n+1}$ derives, in the language of
  $\Tn n$, only what the host at $\Tn n$ derives, and no such
  statement is shown.
\item \emph{The union table.} No consistency sentence of the host at
  $T_\infty$ is built, and nothing is shown about whether that host
  derives such a sentence. The theorem behind \cref{thm:g2}
  (\isn{sri\_tab\_re.hg2\_goedel2\_host}) is stated at every table
  with primitive recursive coders under an interface of indices for
  the checker (\isn{c3x\_ix}), and indices with the interface exist
  at every such table (\isn{sri\_tab\_re.hgt\_ix\_ex}; written out at
  finite lists of constants, \isn{sri\_tab.c3x\_ix\_fin}). For
  $T_\infty$ no primitive recursive coding of the antecedent
  function, which would give the code of $\Tr_j$ as a function of
  $j$, is built, so $T_\infty$ is not shown to be a table with
  primitive recursive coders.
  No sentence of the host at $T_\infty$ that states the consistency
  of every host of the family is built.
\item \emph{The transfer beyond the family.} The frame of
  \S\ref{app:fam-transfer} is stated for an abstract guard and a
  slot. This section uses the frame at the decider of a finite list
  of constants and the refutable slot only.
\item \emph{What is cited.} The proofs of (K1) to (K3), of the frame
  of an arm and the front, of the ground induction, and of
  \cref{lem:faithful} and \cref{thm:g2} are not given in this
  section.
\end{itemize}

\providecommand{\lvlT}[1]{\Tr^{#1}}                         %
\providecommand{\lvlg}{g}                                   %
\providecommand{\lvlM}{M}                                   %
\providecommand{\lvlFI}{F^{\mathrm{in}}}                    %
\providecommand{\lvlFO}{F^{\mathrm{out}}}                   %
\providecommand{\lvlTI}[1]{\mathrm{TI}_{#1}}                %
\providecommand{\lvlTO}[2]{\mathrm{TO}_{#1 \to #2}}         %

\subsection{The level table and its lane}
\label{app:lvl-top}

This section treats the results of \S\ref{sec:level} and
\S\ref{sec:open}: \cref{lem:lvn}, Definition~\ref{def:admits},
\cref{lem:admits}, \cref{thm:lane}, \cref{thm:open} and
\cref{prop:openB}. This section is a \emph{proof sketch} in the sense of the head of this
appendix: it restates each result with its hypotheses and its
Isabelle name, names the key lemma, and gives the structure of the
mechanized proof with each step tied to a named fact; it transcribes
no case of an induction.  The checked proof of each result is the
Isabelle fact named at the result.  The section also says how each proof differs
from the proofs that the appendix gives in full.

\subsubsection{The objects}
\label{app:lvl-obj}

\paragraph{The table.}
The level table $\Tlv$ is a table over the numeral package
(\isn{rga.lvn\_tab}). Its constants are $\kc U$, with the code $10$,
arity $2$ and rank $0$, and $\kc H$, with the code $11$, arity $3$
and rank $1$. For a level term $u$ let $\lvlT{u}$ be the truth term
at the level $u$ (\isn{rga.lvnTO}). The term $\lvlT{u}$ is the
generated truth term for the two constants in which each value
clause for a rule-implication of $\kc U$ or $\kc H$ carries the
\emph{side conjunct} $t_1 \ltn u$ on the first slot $t_1$ of the
rule-implication (\isn{rga.lvnS}). At a numeral, $\lvlT{\bar a}$ is
a closed term (\isn{rga.lvnT}, \isn{rga.lvn\_TO\_num}), written
$\lvlT{a}$. The antecedents are (\isn{rga.lvnAnte\_def},
\isn{rga.lvw\_ante10})
\[
  \ante(\kc U, [w, c]) \;=\; \Acc_{\ltn}(w) \wedge \lvlT{w}\cdot c ,
\]
and $\ante(\kc H, [w, z, h])$ is the statement that every entry of
the coded list $h$ is true at the level $w$ under the coded
environment $z$. The truth term mentions codes of the antecedents,
and the antecedents contain the truth term. The mechanization closes
this circle by two closed terms $K_{\kc U}$ and $K_{\kc H}$
(\isn{rga.lvnKU}, \isn{rga.lvnKH}) obtained by one coded
self-substitution; that the two terms are closed and well-formed is
\isn{rga.lvn\_closed} and \isn{rga.lvn\_wft}, and these two facts are
the hypotheses under which \isn{rga.lvn\_tab} is proved.

\paragraph{Bound lists, checkers, sentences.}
The bound list $\Ba a$ asks, at each of the two constants and at
every slot list with first slot $u$, the one formula
$u \ltn \bar a$ (\isn{rga.lvnB\_def}). The checker at $a$ is the
compiled detector list \isn{rga.lvnL}~$a$: the detector list of the
checker of \S\ref{sec:goedel} at the finite index interface of
$\Tlv$, with the detector of rule (I) replaced by the \emph{bounded
detector} (\isn{rga.chkSriIBIdx}). The bounded detector is the
detector of rule (I) together with one citation: the node cites, at
its own context, a node whose conclusion is the comparison of the
first slot with $\bar a$. The citation is the premise that
rule~($\mathrm{I}_B$) adds to rule (I), so the checker checks that
premise and nothing else beyond the checker of the unbounded host.
The sentence $\Cona a$ is
$\forall p.\ \neg\,\mathrm{Chk}_{\Tlv,\Ba a}(p, \lceil 0 = 1\rceil)$
(\isn{rga.lvnCon\_def}).

\subsubsection{The bounded hosts: \cref{lem:lvn}}
\label{app:lvl-lvn}

\noindent\textbf{\Cref{lem:lvn}}
(\isn{rga.lvn\_faithful}, \isn{rga.lvn\_consistent}).
\vp{classical; derivations in RGA}
\emph{For every number $a$:}
\begin{enumerate}
\item \emph{for every proof list $P$ and every term $c$,
  $\emptyset \rgad \mathrm{Chk}_{\Tlv,\Ba a}(\overline{\lceil P\rceil}, \overline{\lceil c\rceil})$
  if and only if $P$ is a valid proof list of the host at $\Tlv$ and
  $\Ba a$ whose last entry is $\emptyset \vdash c$;}
\item $\emptyset \nhstb{\Tlv}{\Ba a} 0 = 1$.
\end{enumerate}

\pfsketch
Part~1 has three steps.
\begin{enumerate}
\item The table $\Tlv$ is finite, so it has the presentation by
  indices under which the checker is built
  (\isn{rga.sri\_tab\_re\_fin}), and the finite indices for
  membership, arity and antecedent template form an index interface
  (\isn{sri\_tab.c3x\_ix\_fin}). The checker of \cref{thm:g2} is
  built over the same kind of interface.
\item \emph{Key lemma} (\isn{sri\_tab\_re.lvn\_hostLGB\_fires\_iff}).
  At every table with such an interface whose constants are among
  $10$ and $11$ and have positive arity, the compiled list fires at
  the codes of $(P, \Gamma)$ and $c$ if and only if the judgment
  $\Gamma \vdash c$ follows from the entries of $P$ by one step of
  the host at the bound list $\Ba a$. The lemma is the reading
  of the detector list at an arbitrary detector for the introduction
  row (\isn{sri\_tab\_re.c3x\_hostLG\_iff\_bnd}), which matches the
  rows of the host with the detectors one by one, applied to two
  facts. One fact is the correctness of the bounded detector
  (\isn{c3x\_ix.chkSriIB\_correct}): the detector computes the row
  ($\mathrm{I}_B$) at $B = \Ba a$. The hypotheses on the constants
  enter here and nowhere else. The other fact is the reading of the
  detectors for the remaining rows
  (\isn{sri\_tab\_re.c3x\_hostLx\_LX}) at the detector of the
  fixed-point rule that the list contains, which fires exactly at
  the fixed-point rule (\isn{c3x\_ix.c3x\_gfixH\_GX}). The reading
  of the checker of the unbounded host
  (\isn{sri\_tab\_re.c3x\_hostLx\_fires\_iff}) is stated for an
  arbitrary detector of the fixed-point rule under the hypothesis
  that the detector fires exactly at that rule; at the list of this
  section the hypothesis is discharged by the fact just named.
\item A detector list that fires exactly at the steps of a relation
  yields faithfulness of the compiled checker to that relation, for
  closed proofs from no hypothesis
  (\isn{c3x\_chkD.c3x\_faithfulD}); the two directions are
  completeness of \rga for true closed instances of the primitive
  recursive checker and soundness of \rga.
\end{enumerate}
For part~2, the level table is a table over a valued package
(\isn{rga.lvn\_hostv}). Every step of the host at a bound list is a
step of the host at the empty bound list
(\isn{sri\_host.sri\_derivesB\_sub}), and an inclusion of steps
gives an inclusion of derivable judgments
(\isn{sri\_tab.c3x\_entails\_mono}). A derivation of $0 = 1$ at
$\Ba a$ is therefore one of the unbounded host, which
\cref{thm:sound}, part~3, excludes
(\isn{sgf\_hostv.sgf\_consistent}). The argument is part~1 of
\cref{rem:bound} at $\Tlv$.

\paragraph{Difference from the proof of \cref{lem:faithful}.}
The machinery is that of \cref{lem:faithful}
(\S\ref{app:tr-faithful}). The one new
ingredient is the bounded detector with its correctness lemma. A
separate fact, not part of \cref{lem:lvn}, says that a numeral
accepted by the checker is the code of a proof list
(\isn{rga.lvn\_genuine}).

\subsubsection{Bounds that admit introduction:
  Definition~\ref{def:admits} and \cref{lem:admits}, parts~2 and~3}
\label{app:lvl-admits}

\noindent\textbf{Definition~\ref{def:admits}} (\isn{rga.lvnOK}).
\emph{A bound list $B$ admits introduction up to $n$ when, for every
context $\Delta$, every $m \le n$, every constant
$\kc k \in \{\kc U, \kc H\}$ and every slot list with first slot
$u$: if $\Delta \hstb{\Tlv}{B} u\NN$ and
$\Delta \hstb{\Tlv}{B} u \ltn \bar m$, then
$\Delta \hstb{\Tlv}{B} \varphi$ for every formula $\varphi$ that $B$
asks at $\kc k$ and that slot list.}

\smallskip
The context $\Delta$ is arbitrary; no well-formedness is assumed.
The condition speaks of the first slot only. By its form the
condition at $n$ implies the condition at every smaller number
(\isn{rga.lvnOK\_le}).

\medskip
\noindent\textbf{\Cref{lem:admits}, parts~2 and~3}
(\isn{rga.lvnOK\_empty}, \isn{rga.lvbd\_OK\_iff}).
\vp{classical}
\emph{The empty bound list admits introduction up to every number.
The bound list $\Ba c$ admits introduction up to $n$ if and only if
$n \le c$.}

\pfsketch
The empty bound list asks no formula. For $\Ba c$ and $n \le c$
(\isn{rga.lvnOK\_B}): from $\Delta \vdash u\NN$ and
$\Delta \vdash u \ltn \bar m$ with $m \le n \le c$, transitivity of
the comparison gives $\Delta \vdash u \ltn \bar c$, the one formula
that $\Ba c$ asks. The transitivity step is a derivation of \rga at
a variable (\isn{rga.c3x\_lv\_lt\_trans}), carried into the host
and substituted there (\isn{sri\_host.lvn\_ltB\_trans}).

The converse is classical and uses the consistency of the bounded
host. \emph{Key lemma} (\isn{rga.lvbd\_not\_OK\_Suc}): $\Ba a$ does
not admit introduction up to $a + 1$.
\begin{enumerate}
\item Suppose it did. The closed comparison $\bar a \ltn
  \overline{a+1}$ is derivable in \rga, hence in the host at every
  context. The supposition at $u = \bar a$ and $m = a + 1$ gives
  every formula that $\Ba a$ asks at a slot list with first slot
  $\bar a$ (\isn{rga.lvnOK\_kit}), at the empty context. That
  formula is $\bar a \ltn \bar a$.
\item \rga refutes $\bar a \ltn \bar a$: the comparison unfolds to
  an equation between a truncated difference and $0$, the truncated
  difference is $1$ by an induction on $a$ in HOL
  (\isn{rga.lvbd\_gap\_self}), and $1 = 0$ yields every well-formed
  term (\isn{rga.lvbd\_ltR\_self}).
\item So $\emptyset \hstb{\Tlv}{\Ba a} 0 = 1$, contrary to
  \cref{lem:lvn}.
\end{enumerate}
If $\Ba c$ admitted introduction up to some $n > c$, it would admit
introduction up to $c + 1$ by downward closure. No syntactic
argument for the converse is mechanized.

\subsubsection{The derivation of $\Cona a$: \cref{lem:admits},
  part~1}
\label{app:lvl-con}

\noindent\textbf{\Cref{lem:admits}, part~1} (\isn{rga.lvp\_Con}).
\vp{derived, in the host at $\Tlv$ and $B$}
\emph{If the bound list $B$ admits introduction up to $a + 1$, then
$\emptyset \hstb{\Tlv}{B} \Cona a$.}

\smallskip
The statement is a theorem of HOL whose content is one derivation
for each number $a$ and each such $B$. The number $a$ is not a
variable of the host.

\pfsketch
The derivation has the shape of the derivation of the consistency
sentence at a step of the family of tables (\cref{thm:family}): a
fold over the checker's detector list, with a truth term in which
the rule-implication rows of the checker are true. Here the truth
term is $\lvlT{a}$, the closed truth term at the numeral level $a$.
Four layers are mechanized, each by a named fact.

\emph{Layer 1, the fold} (\isn{rga.lvn\_step\_cond},
\isn{rga.lvn\_step\_condCO}). The fold is the step lemma of the
truth kit at a list with a bounded detector
(\isn{c3x\_fkU.c3x\_ConL\_genG}). Its inputs are: the kit instance
at the level $a$ (\isn{rga.lvn\_fkU}), which is the one place where
the hypothesis at $a + 1$, and not only at $a$, is used; the
\emph{bounded introduction arm} (\isn{c3x\_fkS.c3x\_snd\_sriIB}),
which shows that a node of the bounded detector with true cited
premises is true, and which reads the side conjunct
$t_1 \ltn \bar a$ of the value clause from the cited comparison node
(\isn{c3x\_fkS.lvn\_riSCB\_of}); the fact that every number is
accessible in the order of the numbers
(\isn{sgf\_host.sc\_acc\_num}), which supplies the premise of the
step lemma that the mechanization calls the standard node truth (the
side fact of the kit instance is an accessibility atom of the order
of the numbers); and the two premises IN and CO of the arms for
rules (I) and (E), at the level $a$.

\emph{Layer 2, the premise IN} (\isn{rga.lvn\_IN}, under admission
up to $a$). IN says: from the side conjunct $w \ltn \bar a$ and the
antecedent of $\kc U$ at $[w, d]$, the truth atom
$\lvlT{a}\cdot d$ follows. From $w \ltn \bar a$ a finite case split
inside the host gives $w = \bar\imath$ for some $i < a$
(\isn{c3x\_tr.c3x\_lvH\_split}). The antecedent then is
$\Acc_{\ltn}(\bar\imath) \wedge \lvlT{i}\cdot d$, and the inclusion
of the truth term at a level into the truth term at a larger level
(\isn{rga.lvn\_incl\_tab}, for $i \le a$) gives $\lvlT{a}\cdot d$.
At $a = 0$ the case split has no case; the base case uses the separate lemma \isn{rga.lvn\_IN0}.

\emph{Layer 3, the premise CO} (\isn{rga.lvp\_CO}, under admission
up to $a$). CO says: truth at the point of an antecedent gives the
antecedent. A reduction (\isn{rga.lvp\_CO\_of}) brings CO at $a$ to
two transfers of truth for each $l < a$, from $\lvlT{a}$ to
$\lvlT{l}$: one at the point of the antecedent of $\kc U$ and one at
the point of the antecedent of $\kc H$, each at the level $l$. Both
transfers come from the level recursion at $a$ and at $l$, with the accessibility fact at $l$ (\isn{rga.lvp\_ACCL}).

\emph{Layer 4, the level recursion.} For a numeral level $i$ and a
bound list $B$, let $\lvlTI{i}$ be the statement that, at every
well-formed context and every code $c$ of the form the kit calls a
template argument code, with value $m$,
\[
  \lvlT{i}\cdot m \quad\text{yields}\quad
  \lvlT{i}\cdot \lceil \lvlT{i} \text{ applied to } c
     \text{ has the value } 1 \rceil
\]
in the host at $\Tlv$ and $B$ (\isn{rga.lvpTINP}); and let
$\lvlTO{a}{i}$ be the statement that
$\lvlT{a}\cdot \lceil \lvlT{i} \text{ applied to } c \text{ has the
value } 1 \rceil$ yields $\lvlT{i}\cdot m$ (\isn{rga.lvpTOUTP}).

\begin{lem}[The level recursion; \isn{rga.lvp\_lvl}]
\label{lem:lvl-rec}
\vp{classical; a family of admissible rules of the host
at $\Tlv$ and $B$}
If $B$ admits introduction up to $n$, then $\lvlTI{n}$ holds, and
$\lvlTO{n}{i}$ holds for every $i$ such that $B$ admits introduction
up to $i$.
\end{lem}

\pfsketch
By strong induction on $n$ in HOL, for the conjunction of the two
statements. The step (\isn{rga.lvp\_lvl\_step}) uses the induction
hypothesis at every $l < n$ in two forms: truth-out from $l$ to $l$
gives $\lvlTI{n}$ (\isn{rga.lvpTINP\_L}), and truth-in at $l$,
together with a fact about the accessibility atom at $l$ that is
proved on its own (\isn{rga.lvp\_ACCL}), gives $\lvlTO{n}{i}$
(\isn{rga.lvp\_TOUTCL}). The two facts \isn{rga.lvpTINP\_L} and
\isn{rga.lvp\_TOUTCL} are \emph{walks}: derivations of the host that
follow the clauses of the truth term's body one by one
(\isn{c3x\_trc.c3x\_walk\_in}, \isn{c3x\_trcG.c3x\_walk\_out}), with
separate handlers for the clauses of the two rule-implications.
This sketch does not describe the walks beyond their statements.
The statement is a conjunction because the step for each half uses
the other half at all lower levels.

\paragraph{Difference from the step of the family.}
At a step of the family the lower truth term belongs to another
table, the premise IN is an inclusion of that term into the upper
one, and the premise CO is the guarded transfer, one induction on
the upper truth term. Here the table is fixed. The lower truth
terms are the one open truth term at the numerals below $a$; IN is
the finite case split with the inclusion between levels; and CO is
the level recursion, an induction in HOL on the number of the
level. No induction of the host over the level occurs in this
derivation; \S\ref{app:lvl-open} has one.

\subsubsection{Consistency sentences along the bounds:
  \cref{thm:lane}}
\label{app:lvl-lane}

\noindent\textbf{\Cref{thm:lane}}
(\isn{rga.lvn\_cross\_iff}, \isn{rga.lvn\_cross\_pair},
\isn{rga.lvp\_Con0}).
\vp{classical; the derivability halves are derivations in the hosts
at $\Tlv$}
\emph{For all numbers $a$ and $b$:
(1)~$\emptyset \hstb{\Tlv}{\Ba b} \Cona a$ if and only if $a < b$;
(2)~for $a < b$, $\emptyset \hstb{\Tlv}{\Ba b} \Cona a$ and
$\emptyset \nhstb{\Tlv}{\Ba a} \Cona a$;
(3)~$\emptyset \hst{\Tlv} \Cona a$.}

\pfsketch
\emph{Derivability} (\isn{rga.lvn\_cross}, \isn{rga.lvp\_Con0}). By
part~1 of \cref{lem:admits}: for $a < b$ the bound list $\Ba b$
admits introduction up to $a + 1$ by part~3 of that lemma, and the
empty bound list does by part~2.

\emph{Non-derivability} (\isn{rga.lvn\_cross\_not}), for $b \le a$.
Two key lemmas, applied in this order.
\begin{enumerate}
\item \emph{Inclusion between bounds} (\isn{rga.lvn\_incl\_le}).
  For $b \le a$, every judgment $\Gamma \hstb{\Tlv}{\Ba b} c$, at
  every context, is a judgment of the host at $\Ba a$. The lemma is an
  inclusion of derivable judgments and not of steps: an introduction
  at $\Ba b$ has the premise $u \ltn \bar b$, and the introduction
  at $\Ba a$ asks $u \ltn \bar a$, which is a different formula. The
  proof (\isn{sri\_host.c3x\_entB\_bnd\_mono}) is an induction on
  the valid proof list. Every step other than ($\mathrm{I}_B$) is a
  step of both hosts. At a step ($\mathrm{I}_B$) the formula asked
  by the upper bound list is derived from the slot premise and the
  formula of the lower bound list, by the transitivity step of
  \S\ref{app:lvl-admits}; the derived judgments are added, and a
  collection lemma (\isn{sri\_host.c3x\_validB\_all}) joins finitely
  many derivable judgments into one valid proof list.
\item \emph{Second incompleteness at a bound}
  (\isn{rga.lvn\_goedel2}): $\emptyset \nhstb{\Tlv}{\Ba a} \Cona a$.
\end{enumerate}
A derivation of $\Cona a$ at $\Ba b$ with $b \le a$ would by the
inclusion be one at $\Ba a$, contrary to the second key lemma. Part~1
of the theorem combines the two directions, and part~2 is the case
$a < b$ of derivability with the second key lemma at $a$.

\paragraph{Second incompleteness at a bound.}
The fact \isn{rga.lvn\_goedel2} is an instance
(\isn{sri\_tab\_re.lvn\_goedel2\_hostB}) of the generic theorem
behind \cref{thm:g2} (\cref{thm:tr-g2gen}; \isn{g2t.hg2\_goedel2}), with the consistency
of the bounded host (\cref{lem:lvn}, part~2) as its consistency
premise. That premise is classical: the premise comes from soundness. The
instance discharges the obligations of the generic theorem as
follows: the reading of the detector list of \S\ref{app:lvl-lvn};
the shift of the list along a change of table, which here includes
the shift of the bounded detector; the presence of \rga's detectors
in the list; a calculus for the host at a bound list
(\isn{sri\_host.lvn\_gcalcB}); and the existence of a proof list for
each derivable judgment of that calculus
(\isn{sri\_host.lvn\_filt\_prfB}). The calculus is stated for the
entailment of the host restricted to hypotheses that are well-formed
in \rga's language; at the empty context the restriction is void
(\isn{sri\_tab.lvn\_entW\_filt\_empty}).

\paragraph{Difference from the proofs of \cref{thm:g2} and
  \cref{thm:family}.}
The generic theorem is the same. Two things are new. The first is
the calculus at a bounded relation: the rule facts of the host that
the generic theorem consumes are stated, for \cref{thm:g2}
(\S\ref{app:tr-g2}), at the empty bound list only, and for this section they are proved
again at every bound list, with no hypothesis on the bound list. This sketch does not describe those rule
facts beyond their role. The second is the inclusion between
bounds. On the derivation side, the family has a different table at
each step; here the table is fixed and the bound list varies.

\paragraph{The two inclusions and the remark on $\mathit{Con}_{\Tlv}$.}
The body states two inclusions. The inclusion of judgments for
$a \le b$ is \isn{rga.lvn\_incl\_le}, described above. The
inclusion into the unbounded host is an inclusion of steps: every
step of the host at $\Ba a$ is a step of the unbounded host
(\isn{rga.lvn\_incl\_unres}, from
\isn{sri\_host.sri\_derivesB\_sub}). The remark that the unbounded
host does not derive the consistency sentence of its own checker is
the instance of \cref{thm:g2} in its form for finite tables
(\isn{sri\_tab\_re.hg2\_goedel2\_fin}) at the level table, with the
code list $[10, 11]$; the development states it as
\isn{rga.lo4\_not\_Con0}.

\subsubsection{Truth-in and truth-out at an open level:
  \cref{thm:open}}
\label{app:lvl-open}

Let $\lvlg(w, x)$ be the gate point (\isn{rga.lvw\_GP\_def}): the
code, as a term in $w$ and $x$, of the sentence ``the truth term at
the level $w$ applied to the numeral of $x$ has the value $1$''.
The code of the truth term at the level $w$ is itself a term in $w$
(\isn{rga.lvpCT\_def}). Let
\[
  \lvlFI(w, x) \equiv \ri{\kc U}{w, x}{\lvlT{w}\cdot \lvlg(w,x)},
  \qquad
  \lvlFO(w, x) \equiv \ri{\kc U}{w, \lvlg(w,x)}{\lvlT{w}\cdot x}
\]
(\isn{rga.lvw\_FI\_def}, \isn{rga.lvw\_FO\_def}), so that
$\Tin \equiv \forall w.\,\forall x.\,\lvlFI(w,x)$ and
$\Tout \equiv \forall w.\,\forall x.\,\lvlFO(w,x)$
(\isn{rga.lvw\_SinS\_def}, \isn{rga.lvw\_SoutS\_def}). The
antecedent of $\lvlFI(w,x)$ is
$\Acc_{\ltn}(w) \wedge \lvlT{w}\cdot x$, and the antecedent of
$\lvlFO(w,x)$ is $\Acc_{\ltn}(w) \wedge \lvlT{w}\cdot \lvlg(w,x)$.
The conjunct $\Acc_{\ltn}(w)$ is an atom of the fixed-point former
and not a judgment $w\NN$.

\medskip
\noindent\textbf{\Cref{thm:open}}
(\isn{rga.lvw\_Sin}, \isn{rga.lvw\_Sout}).
\vp{derived, in the host at $\Tlv$}
\emph{For every context $\Gamma$ that is well-formed in the language
of $\Tlv$: $\Gamma \hst{\Tlv} \Tin$ and $\Gamma \hst{\Tlv} \Tout$.
The host is the host at the empty bound list.}

\pfsketch
Let $\lvlM(w) \equiv (\forall x.\,\lvlFI(w,x)) \wedge
(\forall x.\,\lvlFO(w,x))$ (\isn{rga.lvw\_M}). The proof has four
parts.

\emph{1. The skeleton} (\isn{rga.lvw\_skel}; at every bound list).
\emph{Key lemma.} If the step condition below holds, then from
$\Gamma \vdash \Acc_{\ltn}(y)$ and $\Gamma \vdash y\NN$ the host
derives $\lvlM(y)$. The derivation is one application of the
fixed-point rule of the host (\isn{sgf\_host.sgf\_ir\_gfix}) to the
body of the accessibility atom of the order of the numbers, with
$\lambda w.\,\lvlM(w)$ as motive. The motive contains
rule-implications, which the fixed-point rule of the host admits
and that of \iga, whose language has no rule-implication, does not;
the body is positive
(\isn{sri\_tab.lvw\_pos\_acc}). The hypothesis that the rule
supplies at an eigenvariable $i$ computes to
$\forall y.\ \neg(y \ltn i) \vee \lvlM(y)$. The \emph{step
condition} (\isn{rga.lvw\_StepP}) is a statement of HOL in rule
form: at every well-formed context $\Delta$ and every well-formed
$l$ with $\Delta \vdash l\NN$, if every well-formed context that
derives all judgments of $\Delta$ derives $\lvlM(v)$ for every
well-formed $v$ of which it derives $v\NN$ and $v \ltn l$, then
$\Delta \vdash \lvlM(l)$. The skeleton instantiates the step
condition at the context extended by the rule's hypothesis and
obtains $\lvlM(v)$ from that hypothesis by universal elimination and
the comparison.

\emph{2. The sentences from the skeleton}
(\isn{rga.lvw\_S\_of\_skel}, \isn{rga.lvw\_S\_of\_skel0}). For
$\Tin$: two universal introductions, at eigen terms $w$ and $x$
with $w\NN$ and $x\NN$; then rule (I) at the slots $w, x$
(\isn{sri\_host.sri\_ir\_IB}). Under the antecedent
$\Acc_{\ltn}(w) \wedge \lvlT{w}\cdot x$, the first conjunct and
$w\NN$ give $\lvlM(w)$ by the skeleton, hence $\lvlFI(w,x)$; rule
(E) (\isn{sri\_host.sri\_ir\_E}) at that rule-implication and the
antecedent gives $\lvlT{w}\cdot\lvlg(w,x)$. The accessibility of
$w$ is taken from the antecedent that rule (I) discharges; it is not
derived from $w\NN$. The proof of $\Tout$ is the same, with the
slot premise $\lvlg(w,x)\NN$ from the term builders of \rga. At a
general bound list this part has one further hypothesis: the
formulas that the bound list asks at $\kc U$ and number slots are
derivable. At the empty bound list that hypothesis is void.

\emph{3. The step condition at the empty bound list}
(\isn{rga.lvw\_Step}). Given $l\NN$ and the induction hypothesis
below $l$, the two conjuncts of $\lvlM(l)$ are obtained by universal
introduction and rule (I), with bodies given by the next part.

\emph{4. The two transfers at the level term $l$.}
\begin{itemize}
\item Truth-in (\isn{rga.lvw\_TIN}): from $\lvlT{l}\cdot x$ derive
  $\lvlT{l}\cdot\lvlg(l,x)$. The derivation is the ground induction
  of the truth term (\isn{c3x\_tr.c3x\_tr\_ind}), which is the
  fixed-point rule at the truth term's own body, whose step is the
  truth-in walk over the body
  (\isn{c3x\_trc.lvw\_walkI}, an instance of
  \isn{c3x\_trc.c3x\_walk\_in}).
\item Truth-out (\isn{rga.lvw\_TOUT}): from
  $\lvlT{l}\cdot\lvlg(l,x)$ derive $\lvlT{l}\cdot x$. The derivation
  is an induction on the depth of the evaluation that the truth
  term describes (\isn{c3x\_trG.c3x\_DI}), whose step is the truth-out
  walk (\isn{c3x\_trcG.lvw\_walk}, an instance of
  \isn{c3x\_trcG.c3x\_walk\_out}). The motive of the depth induction
  carries the conjunct $l\NN$; the conjunct is used where the
  reading of the motive refutes a reflexive comparison.
\end{itemize}
In both transfers the clauses of the body for rule-implications at
levels $v \ltn l$ are handled by the induction hypothesis $\lvlM(v)$
(\isn{rga.lvp\_RIiO}, \isn{rga.lvp\_RIoA}). Both run at an instance
of the truth kit in which the level is a term with a free variable
(\isn{rga.lvo\_trc0}). The walks are the walks of
\S\ref{app:lvl-con}; this sketch does not describe them beyond
their statements.

\paragraph{Difference from the proofs given in full.}
Against the level recursion of \S\ref{app:lvl-con}: there the level
is a number of HOL and the induction over levels is an induction in
HOL that yields one derivation per level; here the level is a
variable of the host and the induction over levels is one
application of the fixed-point rule of the host along the
accessibility atom. In this respect the skeleton resembles the
derivation of the well-foundedness sentence of the Veblen order
(\cref{thm:veblen}), where the motive of the fixed-point rule also
contains rule-implications. Against the fold of \cref{thm:conIGA} (\S\ref{app:tr-fold}):
no checker occurs here; the result is the pair of transfer
sentences.

\subsubsection{The bounded forms: \cref{prop:openB}}
\label{app:lvl-openB}

Let $\Tin_b \equiv \forall w.\ (w \ltn \bar b \to
\forall x.\,\lvlFI(w,x))$ and $\Tout_b$ likewise with $\lvlFO$
(\isn{rga.lvw\_SinBS\_def}, \isn{rga.lvw\_SoutBS\_def}). The arrow
is the implication of the host, defined from negation and
disjunction; it is not a rule-implication. For each number $b$
there is one such pair of sentences.

\medskip
\noindent\textbf{\Cref{prop:openB}}
(\isn{rga.lvw\_SinB}, \isn{rga.lvw\_SoutB};
\isn{rga.lvw\_SinB\_B}, \isn{rga.lvw\_SoutB\_B};
\isn{rga.lvbd\_SinB\_of\_S}, \isn{rga.lvbd\_SoutB\_of\_S}).
\vp{part~1 derived, in the hosts at $\Tlv$; part~2 classical,
admissible rules of these hosts}
\emph{Let $\Gamma$ be well-formed in the language of $\Tlv$.
\begin{enumerate}
\item If the bound list $B$ admits introduction up to $b$, then
  $\Gamma \hstb{\Tlv}{B} \Tin_b$ and
  $\Gamma \hstb{\Tlv}{B} \Tout_b$. In particular both judgments hold for
  $B = \Ba c$ with $b \le c$.
\item At every bound list $B$: if $\Gamma \hstb{\Tlv}{B} \Tin$ then
  $\Gamma \hstb{\Tlv}{B} \Tin_b$, and likewise for $\Tout$.
\end{enumerate}}

\pfsketch
Part~1 does not use \cref{thm:open} or the open walk; the
mechanization checks this independence by a test on the proof's
dependencies. Its steps:
\begin{enumerate}
\item universal introduction for $w$; introduction of the
  implication, which uses that the comparison $w \ltn \bar b$ is
  decided at every number (\isn{rga.c3x\_lv\_ltR\_B}, a fact of \rga
  carried into the host); universal introduction for $x$;
\item under $w \ltn \bar b$, the finite case split
  (\isn{c3x\_tr.c3x\_lvH\_split}) gives the cases $w = \bar\imath$
  with $i < b$;
\item at each numeral level $i < b$, the rule-implication
  $\lvlFI(\bar\imath, x)$ is introduced by rule ($\mathrm{I}_B$).
  The body comes from the level recursion (\cref{lem:lvl-rec}) at
  the level $i$, through the equality of the open truth term at a
  numeral with the closed one (\isn{rga.lvn\_TO\_num}) and the form
  of the gate point at a numeral level (\isn{rga.lvw\_GP\_num}).
  The formulas that $B$ asks are derivable because $B$ admits
  introduction up to $b$ and the closed comparison
  $\bar\imath \ltn \bar b$ is derivable;
\item the result is carried along the equation $w = \bar\imath$
  (\isn{rga.lvw\_FI\_eq}, \isn{rga.lvw\_FO\_eq}).
\end{enumerate}
The instance at $\Ba c$ is by part~3 of \cref{lem:admits}. Part~2
is two universal eliminations on $\Tin$, the decided comparison,
and introduction of the implication; no condition on the bound list
is used.

\paragraph{Difference.}
Part~1 collects the derivations of \S\ref{app:lvl-con}, one per
numeral below $b$, under one quantifier of the host that is bounded
by a numeral. \Cref{thm:open} quantifies over a level without a
numeral bound, by an induction of the host.

\subsubsection{Bounds along the notation order:
  \cref{thm:lanecnf}}
\label{app:lvl-cnf}

\noindent\textbf{\Cref{thm:lanecnf}}
(\isn{rga.lcx\_cross\_iff}, \isn{rga.lcx\_cross\_pair},
\isn{rga.lcd\_Con0}).
\vp{classical; the derivability halves are derivations in the hosts
at $\Tlc$}
\emph{For all numbers $a$ and $b$:
(1)~$\emptyset \hstb{\Tlc}{\Bc b} \Conc a$ if and only if
$a \ltcr b$;
(2)~for $a \ltcr b$, $\emptyset \hstb{\Tlc}{\Bc b} \Conc a$ and
$\emptyset \nhstb{\Tlc}{\Bc a} \Conc a$;
(3)~$\emptyset \hst{\Tlc} \Conc a$.}

\smallskip
The numbers $a$ and $b$ are quantified in HOL and are not assumed to
be codes.  The relation $a \ltcr b$ is the HOL reading
\isn{rga.sri\_cnf\_lt} of the comparison term $\ltc$
(\isn{rga.sri\_cnfR}), in which a number that is not a code is read
as $0$.

\paragraph{The parametric layer.}
Every object of \S\ref{app:lvl-obj} is defined at a comparison term
$R$ (\isn{Rv}), with a relation on the numbers as its reading
(\isn{Ltv}): the antecedents, the diagonal codes, the truth term at
a level term, the bound list \isn{lvgB}~$R$~$a$, the detector list
and the sentence \isn{lvgCon}~$R$~$a$.  The facts of
\S\ref{app:lvl-lvn}--\S\ref{app:lvl-openB} that depend on the
comparison have one proof each, at the parametric form, under the
laws of the locales \isn{lvg0} (order laws), \isn{lvg} (body and
literal laws) and \isn{lvgb} (decidedness) and under the
accessibility law \isn{rga.lvgAccLaw}; the facts named in those
sections are the instances at the numeral comparison
(\isn{rga.lvg0\_num}, \isn{rga.lvg\_num}, \isn{rga.lvgb\_num},
\isn{rga.lvgAccLaw\_num}).  The order package is not among the laws:
that the package is valued is a premise of
\isn{lvg0.lvg\_goedel2}, of the consistency of the bounded hosts and
of \isn{lvg0.lcx\_cross\_not}, and not of the derivations
(\isn{lvg.lcx\_cross}, \isn{lvg.lcl\_Con0g}).  The instance at the notation order is
given by \isn{rga.lcd\_lvg0}, \isn{rga.lcd\_lvg}, \isn{rga.lcd\_lvgb}
and \isn{rga.lcd\_accLaw}, and the package of the codes is valued
(\isn{rga.sri\_cnf\_ordv}).

In place of Definition~\ref{def:admits} the parametric layer has a
condition at one level.  A bound list $B$ \emph{admits the level}
$a$ (\isn{rga.lvgOK}) when, wherever the host at $B$ derives that a
term $u$ is a number and that $R\,u\,\bar a$, it derives every
formula that $B$ asks at a level slot $u$.  The empty bound list
admits every level.  The bound list \isn{lvgB}~$R$~$c$ admits the
level $n$ when $n = c$ or $n$ is below $c$ in the reading
(\isn{lvg0.lvgOK\_B}): the formula asked is $R\,u\,\bar c$, and it
follows from $R\,u\,\bar n$ by the closed comparison of $n$ with $c$
and transitivity.

\paragraph{The ``if'' direction and part~3}
(\isn{lvg.lcx\_cross}, at the notation order
\isn{rga.lcx\_cnf\_cross}; \isn{rga.lcd\_Con0}).
\vp{derived, in the host at the bound list}
The key lemma is the derivation of the sentence at a bound list that
admits the level (\isn{lvg.lcx\_Con}): under the accessibility and
decidedness laws, if $B$ admits the level $a$,
and at every context the host at $B$ derives the formulas that $B$
asks at the level slot $\bar a$, then the host at $B$ derives the
sentence at $a$ from no hypothesis.  For $a$ below $c$ in the
reading, the bound list at $c$ satisfies both hypotheses: it admits
the level $a$ by the fact just named, and the formula it asks at the
slot $\bar a$ is the closed comparison of $a$ with $c$
(\isn{lvg0.lvg\_OK\_kit}).  Part~3 (\isn{rga.lcd\_Con0}, an
instance of \isn{lvg.lcl\_Con0g}) is the fold at the empty bound
list, with its own CO cell (\isn{lvg.lcl\_COg}), which does not take
the decidedness law, and the IN cell \isn{lvg0.lcx\_IN} at the empty
list; its one premise on the comparison besides the laws of
\isn{lvg} is the accessibility law.

\pfsketch
The derivation is the fold of \S\ref{app:lvl-con}, layer~1, at the
parametric form (\isn{lvg.lvg\_step\_cond}), with its two premises IN
and CO at the level $a$ supplied by \isn{lvg0.lcx\_IN} and
\isn{lvg.lcx\_CO}.  The hypothesis at $a + 1$ of
\cref{lem:admits}, which the kit instance of \S\ref{app:lvl-con}
uses, is here the second hypothesis of the key lemma: the formulas
asked at the slot $\bar a$ itself.  The difference from
\S\ref{app:lvl-con} is in layers~2 to~4.  There, the side conjunct
$w \ltn \bar a$ is split inside the host into the finitely many
cases $w = \bar\imath$ with $i < a$, and the transfers between
levels are obtained by an induction in HOL on the number of the
level (\cref{lem:lvl-rec}).  Here there is no split over levels and
no induction in HOL on a level.
\begin{itemize}
\item \emph{IN} (\isn{lvg0.lcx\_IN}).  From the side conjunct that
  $w$ is below $\bar a$ and the antecedent of $\kc U$ at $[w, d]$,
  the truth atom at the level $a$ follows by an inclusion from the
  truth term at the level term $w$ into the truth term at the
  numeral level $a$ (\isn{lvg0.lcx\_incl}), at a level term and not
  at a numeral.  The inclusion uses transitivity of the comparison
  and the admission of the level $a$.
\item \emph{CO} (\isn{lvg.lcx\_CO}).  Truth at the level $a$ at the
  point of an antecedent gives the antecedent, through a transfer
  from the truth term at the numeral level $a$ to the truth term at
  an open level $w$ (\isn{lvg.lcx\_X}) and the truth-in step at the
  level $w$ itself (\isn{lvg.lcx\_conj\_in}).  The value clause that
  is read carries the side literal ``$w$ is below $\bar a$'', and
  the derivation carries this literal as a hypothesis.  The
  same-level steps are the bounded read-backs of the induction over
  levels of \S\ref{app:lvl-open}, in the form that carries a bound
  hypothesis; they open the hypothesis $R\,w\,\bar a$ by the host's
  rule for the implication, and this is where the decidedness law
  enters.  The accessibility law supplies the accessibility conjunct
  of the antecedent of $\kc U$.
\end{itemize}
The development checks that the proof of \isn{lvg.lcx\_cross} cites
neither the case split over the levels
(\isn{c3x\_tr.c3x\_lvH\_split}) nor the level recursion
(\isn{rga.lvp\_lvl}), no instance at the numeral comparison and no
soundness theorem.  At the numeral comparison the
statement of \isn{lvg.lcx\_cross} is that of \isn{rga.lvn\_cross},
and the development checks the identity of the two statements; the
proof of \S\ref{app:lvl-con} is kept, so that statement has two
proofs.  This sketch does not describe the cells beyond their
statements.

\paragraph{The ``only if'' direction}
(\isn{lvg0.lcx\_cross\_not}, at the notation order
\isn{rga.lcx\_cnf\_cross\_not}).
\vp{classical}
For numbers with $a \not\ltcr b$,
$\emptyset \nhstb{\Tlc}{\Bc b} \Conc a$.  Three steps, applied in
this order.
\begin{enumerate}
\item \emph{The inclusion law at numbers} (\isn{rga.lcx\_cnf\_NI};
  a derivation of \rga).  If $a \not\ltcr b$, then at every context
  $\Gamma$ and every term $u$,
  $\Gamma \rgad u\NN$ and $\Gamma \rgad u \ltc \bar b$ imply
  $\Gamma \rgad u \ltc \bar a$.  The case distinction is made in
  HOL: first on whether the projection of $b$ is $0$, and where it
  is not, on the value of the three-way comparison of the
  projections of $a$ and $b$.  Each case is a derivation of \rga.
  \begin{itemize}
  \item \emph{The projection of $b$ is $0$} (that is, $b = 0$ or $b$
    is not a code).  The hypothesis $u \ltc \bar b$ then says that
    the projection of $u$ is below $0$, which \rga refutes; the
    conclusion follows from the refutation.  This case makes no
    assumption on $a$.
  \item \emph{The projection of $b$ is not $0$, and $b$ is below
    $a$.}  The conclusion is downward closure
    with a closed comparison: a term that \rga derives to be below
    $\bar b$ is below $\bar c$ for every number $c$ with
    $b \ltcr c$ (\isn{rga.lnp\_cnf\_dn}).
  \item \emph{The projection of $b$ is not $0$, and the projections
    of $a$ and $b$ compare equal.}  The projection of $a$ is then
    not $0$ either, so both projections are valid codes, which \rga
    derives by closed computation,
    and the antisymmetry of the comparison, a derivation of \rga
    (\isn{rga.c3\_antisym}), applied at the two closed numerals,
    gives that the two projections are equal; the hypothesis is
    rewritten along this equation.
  \end{itemize}
  The remaining value of the comparison, the projection of $a$ below
  that of $b$, is excluded by the hypothesis $a \not\ltcr b$.  No semantic fact is used: the facts of HOL that
  select the case are computations of the comparison's value, and
  the development checks that the proof cites no soundness theorem
  and no reading of an \rga derivation.
\item \emph{Inclusion of judgments} (\isn{lvg0.lcx\_incl\_NI}).
  Under the conclusion of step~1, every judgment of the host at the
  bound list at $b$, at every context, is a judgment of the host at
  the bound list at $a$.  The proof is that of the inclusion between
  bounds of \S\ref{app:lvl-lane}, by the same induction on the valid
  proof list (\isn{sri\_host.c3x\_entB\_bnd\_mono}): at a step
  ($\mathrm{I}_B$) the formula $u \ltc \bar a$ that the bound list
  at $a$ asks is derived from the slot premise and the formula
  $u \ltc \bar b$ of the bound list at $b$, here by step~1 in the
  place of the transitivity step.
\item \emph{Second incompleteness at the bound $a$}
  (\isn{rga.lcd\_not\_Con}, an instance of \isn{lvg0.lvg\_goedel2}):
  $\emptyset \nhstb{\Tlc}{\Bc a} \Conc a$.  This is the fact of
  \S\ref{app:lvl-lane} at the parametric form, with the consistency
  of the bounded host (\isn{rga.lcd\_consistent}) as its consistency
  premise; that premise comes from soundness at the valued package
  of the codes, and soundness enters the ``only if'' direction at
  this place only.
\end{enumerate}
A derivation of $\Conc a$ at $\Bc b$ with $a \not\ltcr b$ would by
step~2 be one at $\Bc a$, contrary to step~3.  Part~1 of the theorem
combines the two directions (\isn{rga.lcx\_cross\_iff}); part~2 is
the ``if'' direction with step~3 at $a$ (\isn{rga.lcx\_cross\_pair}),
and \isn{rga.lcx\_cross\_pair\_faithful} adds the faithfulness of
the checker at $a$ (\isn{rga.lcd\_faithful}).  At the pair
$\cdn{\omega}$, $\cdn{\omega+1}$ the fact
\isn{rga.lcd\_proper\_om\_om1} joins the inclusion between the two
bounds at every context (\isn{rga.lcd\_incl\_om\_om1}) with the two
conjuncts of \isn{rga.lcx\_cross\_pair} at that pair
(\isn{rga.lcd\_om\_lt\_om1} gives its premise), and
\isn{rga.lcd\_proper\_om\_om1\_set} derives from the three conjuncts a
proper inclusion of the sets of judgments from no hypothesis; its
proof uses $\Conc{\cdn{\omega}}$ as the member of the difference.  Neither fact
has the faithfulness conjunct, which
\isn{rga.lcx\_cross\_pair\_om\_om1} has.

\paragraph{Difference from the proof of \cref{thm:lane}.}
For the ``only if'' direction the proof of \cref{thm:lane} uses the
inclusion between bounds for $b \le a$, which is available because
the order of the numbers is linear.  At the notation order the
relation $\ltcr$ is defined on all numbers and $a \not\ltcr b$ does
not give $b = a$ or $b \ltcr a$: two numbers that are not codes are
both read as $0$, and so are a number that is not a code and $0$.
Step~1 covers these pairs by its first case (the projection of $b$
is $0$), which makes no assumption on $a$.  Its third case arises
only when $a$ and $b$ are the same code.  With step~1 the
equivalence is stated with no premise on $a$ and $b$.  The inclusion between bounds in the
other direction, for $b = c$ or $b \ltcr c$
(\isn{rga.lcd\_incl\_le}, an instance of \isn{lvg0.lvg\_incl\_le}),
is the inclusion of \S\ref{app:lvl-lane} at the parametric form.

\paragraph{The skeleton.}
The fact \isn{lvg0.lbm\_skelg} is the skeleton of
\S\ref{app:lvl-open} with the motive as a parameter: at every bound
list and every motive $M$ of the table's language with $\lambda M$
closed, from the step condition for $M$ (a premise in HOL: at every
level $l$, from $M$ at every level below $l$ along $R$, $M$ at $l$),
the accessibility of a number term $y$ along $R$ and $y\NN$, the
host derives $M$ at $y$.  The accessibility law at the notation
order (\isn{rga.lcd\_accLaw}) supplies the accessibility premise at
every well-formed number term.  The fact \isn{lvg0.lcz\_indg} is the
skeleton with its accessibility premise discharged by the
accessibility law, which it takes as a premise on $R$; the fact
\isn{rga.lcd\_ind} is its instance at the notation order
(\isn{rga.lcd\_lvg0}), where the law is \isn{rga.lcd\_accLaw}, so
that the motive, the step condition, the context and the number
term $y$ are its remaining premises.  Both are at every bound list.

\paragraph{The membership of level classes: \cref{prop:classmem}}
(\isn{lvg.tcm\_mem}; the instances \isn{rga.tcm\_mem\_num},
\isn{rga.tcm\_mem\_cnf}, \isn{rga.tcm\_mem\_om},
\isn{rga.tcm\_mem\_fin\_om}, \isn{rga.tcm\_mem\_om\_om1}).
\vp{derived, in the host at the empty bound list}
The general statement is at a comparison term $R$ with the laws of
the locale \isn{lvg} and the accessibility law
\isn{rga.lvgAccLaw}.  \emph{For every number $b$, every context
$\Gamma$ that is well-formed in the language of the table and every
well-formed term $u$ of \rga's language: if the host at the empty
bound list derives $u\NN$ and $R\,u\,\bar b$ at $\Gamma$, then it
derives at $\Gamma$ the antecedent of $\kc U$ at the slots $\bar b$
and $\clp{\cset}{\Vl{u}}$,}
\[
  \Acc_R(\bar b) \,\wedge\, \lvlT{b}\cdot(\clp{\cset}{\Vl{u}})
\]
(\isn{rga.lvgAnte\_def}).  The objects are those of
\S\ref{sec:classmem}: the class name $\cln{u}{c}$
(\isn{rga.tc0\_tc\_def}), the point $\clp{c}{y}$
(\isn{rga.tc0\_W\_def}), the predicate $\Setz$ with its body
(\isn{rga.tc0\_Set\_def}, \isn{rga.tc0\_Phi0\_def}), the numeral
$\cset$ of the
code of $\Setz$ at a variable (\isn{rga.tc0\_cS\_def}) and the level
class $\Vl{u} = \cln{u}{\cset}$.  The lower level $u$ is a term and
may have free variables; the upper level is a numeral.

The literal definitions of $\Setz$ are these four, from the
predicate down to the innermost part of its body
(\isn{rga.tc0\_Set\_def}, \isn{rga.tc0\_Phi0\_def},
\isn{rga.tc0\_B\_def}, \isn{rga.tc0\_M\_def}):
\isastmt{tc0-Set-def}
\isastmt{tc0-Phi0-def}
\isastmt{tc0-B-def}
\isastmt{tc0-M-def}
Variables are de Bruijn indices.  In \isn{tc0\_Phi0} the index $0$
is the argument $a$ and the index $1$ is the predicate $X$ of the
fixed point.  The two existential quantifiers of the second clause
bind the level $u$ and the body code $c$, and the two universal
quantifiers of \isn{tc0\_B} bind $y$ and $w$; inside
\isn{tc0\_M} the indices $0$ to $5$ are therefore $w$, $y$, $c$,
$u$, $a$ and $X$, and \isn{sri\_F 10} is the rule-implication of
the constant $\kc U$.  These are the clauses of the display in
\S\ref{sec:classmem}.

\pfsketch
The first conjunct is the accessibility law at the numeral $\bar b$.
The second conjunct is obtained in four steps.
\begin{enumerate}
\item \emph{Truth-in for $\Setz$ at a class name}
  (\isn{c3x\_trc.tc0\_tin\_cxc}).  In the frame of a generated truth
  term for a table that has the binary constant $\kc U$, let $x$ and
  $c$ be well-formed terms that the host derives to be numbers.  The
  fact concludes that the truth term gives the value $1$ to the code
  of $\Setz$ applied to the numeral code of the name $\cln{x}{c}$.
  Its premise is a step for the rule-implication: at every
  well-formed context that derives the judgments of $\Gamma$, and
  for well-formed number terms $w$ and $y$ of that context with
  $w = \clp{c}{y}$ derived, the truth term gives the value $1$ to
  the code of the rule-implication $\ri{\kc U}{x, w}{\Setz(y)}$.  The
  proof of the fact uses of the body code $c$ only that $c$ is
  well-formed and derived to be a number; the level slot $x$ and the
  body code $c$ are arbitrary such terms, and the truth term is the
  one of the frame.  The fact is used with the truth term at the
  level $b$, with $x = u$ and with $c = \cset$.
\item \emph{The step for the rule-implication}
  (\isn{lvg0.lvp\_RIiOg}).  This fact is the truth introduction, at
  the truth term of a level, for the code of a rule-implication of
  $\kc U$ whose level slot $u$ the host derives to be below that
  level.  With the level $\bar b$, its premises are supplied as
  follows.  The side literal $R\,u\,\bar b$ is the hypothesis of the
  statement.  The rule-implication itself, in the form
  $\ri{\kc U}{u, w}{Q\cdot y}$ with the \emph{member predicate}
  $Q = \lambda v.\ \lvlT{u}\cdot(\clp{\cset}{v})$, is introduced by
  rule (I) of the host: the antecedent of $\kc U$ at the slots $u$
  and $w$, rewritten along $w = \clp{\cset}{y}$, contains the truth
  atom $\lvlT{u}\cdot(\clp{\cset}{y})$.  The remaining premise on
  $Q$ asks, from $Q\cdot y$, the truth at the level $b$ of the code
  of $\Setz$ applied to the numeral code of $y$ (step~3).  The last
  premise asks the motive $\lvlM$ of the induction over levels of
  \S\ref{app:lvl-open}, at the comparison $R$, at the number terms
  below $\bar b$.  The host
  derives $\lvlM$ at every number term (\isn{lvg.tcm\_lvwMg}), by
  instantiating the parametric forms of the two sentences of
  \cref{thm:open} at the empty bound list (\isn{lvg.lvw\_Sing},
  \isn{lvg.lvw\_Soutg}); the comparison in that premise is not used.
\item \emph{From the lower level to the upper level}
  (\isn{lvg0.lcx\_incl} at the empty bound list).  The inclusion
  that the IN cell above uses, from the truth term at a level term that the
  host derives to be below $\bar b$ into the truth term at the
  numeral level $b$, is applied to the truth atom
  $\lvlT{u}\cdot(\clp{\cset}{y})$ of the member.  The lower level is
  the term $u$, and the upper level is closed.
\item \emph{The code bridge} (\isn{rga.tc0\_cS\_pt}; a derivation of
  \rga).  For a number term $y$, the point $\clp{\cset}{y}$ equals
  the point with the value $1$ at the code of $\Setz$ applied to the
  numeral code of $y$.  The bridge is used in step~3 at the member
  $y$, and once more at the name $\Vl{u}$, to write the conclusion of
  step~1 as the second conjunct.
\end{enumerate}

The instance at the numeral comparison is \isn{rga.tcm\_mem\_num}, by
\isn{rga.lvg\_num} and \isn{rga.lvgAccLaw\_num}, and the instance at
the notation order is \isn{rga.tcm\_mem\_cnf}, by \isn{rga.lcd\_lvg}
and \isn{rga.lcd\_accLaw}.  The fact \isn{rga.tcm\_mem\_om} is
\isn{rga.tcm\_mem\_cnf} at $b = \cdn{\omega}$.  The facts
\isn{rga.tcm\_mem\_fin\_om} and \isn{rga.tcm\_mem\_om\_om1} take the
numerals of $\cdn{n}$ and of $\cdn{\omega}$ as $u$, and their
comparisons with $\cdn{\omega}$ and with $\cdn{\omega+1}$ are
derivations of \rga (\isn{rga.lcd\_fin\_lt\_omR},
\isn{rga.lcd\_om\_lt\_om1R}).  Nothing about $\omega$ is used beyond
its code being a number and these two derivable comparisons,
$\cdn{n} \ltc \cdn{\omega}$ and
$\cdn{\omega} \ltc \cdn{\omega+1}$; in the uniform instance
\isn{rga.tcm\_mem\_om} the comparison is a hypothesis.

\vp{classical}
The development checks the proof of \isn{lvg.tcm\_mem} against a
list of named facts and a filter on names.  The proof cites no
theorem that the check's list or name filter marks as a soundness
theorem, neither the case split over the levels nor the level
recursion, and no truth-out for $\Setz$; and of the facts at the
numeral comparison on the check's list, one enters that proof, at one
place only, as the witness of a locale premise for four syntactic
facts about the body of $\Setz$ (closedness, freshness and the bound
on the number of arguments of a node).  The host of the statement at $\Tlc$ is the
unbounded host at $\Tlc$, which does not derive $0 = 1$ from no
hypothesis (\isn{rga.lcd\_consistent0}).  The limits of the statement
are among those stated in \S\ref{sec:classes} with the three
propositions about level classes: no bounded host, a closed upper
level that is quantified in HOL, and no negation of a membership.
The proposition itself has no quantifier of a host over a level and
says nothing about the derivability of $\Setz$ at a level class; the
two paragraphs that follow treat the sentence that quantifies over
the lower level (\cref{prop:classall}) and the derivability of
$\Setz$ (\cref{prop:classset}).

\paragraph{The sentence over the lower level: \cref{prop:classall}}
(\isn{lvg.tcs\_mem\_all}, \isn{lvg.tcs\_mem\_allG}; the instances
\isn{rga.tcs\_mem\_all\_om}, \isn{rga.tcs\_mem\_all\_omV}; with
\isn{rga.tcs\_noncode\_lt\_om}).
\vp{derived, in the host at the empty bound list}
The general statement is at a comparison term $R$ with the laws of
the locale \isn{lvg}, the accessibility law \isn{rga.lvgAccLaw} and
the decidedness law of the locale \isn{lvgb}.  \emph{For every number
$b$ and every context $\Gamma$ that is well-formed in the language of
the table, the host at the empty bound list derives at $\Gamma$ the
sentence}
\[
  \forall v.\ (R\,v\,\bar b) \to
    \bigl(\Acc_R(\bar b) \,\wedge\,
          \lvlT{b}\cdot(\clp{\cset}{\Vl{v}})\bigr) .
\]
In exported form:
\isastmtLoc{tcs-mem-all+1}

\pfsketch
The proof applies three rules of the host and then the membership
fact \isn{lvg.tcm\_mem} of the preceding paragraph.
\begin{enumerate}
\item \emph{Universal introduction in extension form}
  (\isn{kS.sgv\_wpI\_allW}).  It suffices to derive the body of the
  sentence at $w$, for every context $\Delta$ that is well-formed in
  the language of the table and derives the judgments of $\Gamma$,
  and every well-formed term $w$ of \rga's language with
  $\Delta \vdash w\NN$.  The body at $w$ is the implication from the
  literal $R\,w\,\bar b$ to the antecedent of $\kc U$ at the slots
  $\bar b$ and $\clp{\cset}{\Vl{w}}$, because the comparison term,
  the numeral, the numeral $\cset$, the accessibility term and the
  truth term at a numeral level are closed.
\item \emph{The literal is decided.}  By the decidedness law at a
  numeral right argument, \rga derives $(R\,w\,\bar b)\BB$ from
  $w\NN$ (\isn{lvgb.lg\_B\_num}), and the host inherits this
  derivation of \rga.
\item \emph{Implication introduction at a decided antecedent}
  (\isn{kS.ir\_impI\_bool}).  With step~2 it remains to derive the
  consequent at the context $\Delta$ extended by the hypothesis
  $R\,w\,\bar b$.
\item \emph{Membership.}  The extended context is well-formed in the
  language of the table, derives $w\NN$ by weakening and derives
  $R\,w\,\bar b$ as its hypothesis.  The fact \isn{lvg.tcm\_mem} at
  $u = w$ gives the consequent.
\end{enumerate}
The decidedness law enters at step~2 and nowhere else; the
accessibility law enters through \isn{lvg.tcm\_mem}.

The guarded form \isn{lvg.tcs\_mem\_allG} has a guard
$\mathit{gd}$, a function of HOL from terms to terms, with three
premises: $\mathit{gd}$ commutes with substitution, sends well-formed
terms to well-formed terms, and \rga derives
$(\mathit{gd}\,w)\BB$ from $w\NN$.  Its sentence has the conjunction
of $\mathit{gd}\,v$ and $R\,v\,\bar b$ as the antecedent.  The proof
is the proof above, with the conjunction decided in \rga from the two
decidedness facts, and with the literal taken from the hypothesis as
its second conjunct.  The instance \isn{rga.tcs\_mem\_all\_om} is the
unguarded theorem at the laws of the comparison of codes
(\isn{rga.lcd\_lvg}, \isn{rga.lcd\_accLaw}, \isn{rga.lcd\_lvgb}) and
at $b = \cdn{\omega}$.  The instance \isn{rga.tcs\_mem\_all\_omV} is
the guarded theorem at the same laws and the same $b$, with the
guard $\neg(\mathrm{isCNF}(w) = 0)$; \rga decides this guard at
numbers because the test of the codes is a total function there.

\vp{a derivation of \rga}
The fact \isn{rga.tcs\_noncode\_lt\_om} is behind the reading of the
unguarded sentence after \cref{prop:classall}:
\isastmt{tcs-noncode-lt-om}
Its premise is a computation in HOL: the test of the codes has the
value $0$ at $k$.  The projection of such a number $k$ is the
projection of $0$ (\isn{rga.sri\_cnfP\_def}); the number $0$ is
$\cdn{0}$, and $\cdn{0} \ltcr \cdn{\omega}$
(\isn{rga.lcd\_fin\_lt\_om} at $n = 0$); so $k \ltcr \cdn{\omega}$,
and the order law for related numbers gives the derivation of \rga.
The fact is stated at numerals $\bar k$, for numbers $k$ of HOL; the
development states no sentence of \rga or of a host that says this
of all numbers that are not codes.

\paragraph{The set predicate and foundation: \cref{prop:classset}}
(\isn{lvg.tc0\_V\_laneg}, \isn{lvg.tc0\_V\_foundg},
\isn{lvg.tcs\_self\_bot}; with \isn{lvg.tc0\_tout\_setg} and
\isn{lvg.tc0\_V\_mem\_setg}; the instances \isn{rga.tcs\_set\_cnf},
\isn{rga.tcs\_set\_om}, \isn{rga.tcs\_set\_om1},
\isn{rga.tcs\_found\_om}).
\vp{derived, in the host at the empty bound list}
Parts~1, 2 and~4 are stated at a comparison term $R$ with the laws of
the locale \isn{lvg}; they take neither the accessibility law nor
the decidedness law.  Part~3 takes the accessibility law in addition.
The exported form of part~2 is
\isastmtLoc{tc0-V-foundg+1}
where the consequent \isn{tc0\_bot} is
\isastmt{tc0-bot-def}

\pfsketch[ of parts~1 and~2]
The four facts \isn{lvg.tc0\_tout\_setg},
\isn{lvg.tc0\_V\_mem\_setg}, \isn{lvg.tc0\_V\_laneg} and
\isn{lvg.tc0\_V\_foundg} follow the proofs of four facts at the
numeral comparison, \isn{rga.tc0\_tout\_set},
\isn{rga.tc0\_V\_mem\_set}, \isn{rga.tc0\_V\_lane} and
\isn{rga.tc0\_V\_found} of the session \isn{SIGA\_TC0}.  In each
proof the facts at the numeral comparison are replaced by their
forms at a comparison term: the host of the table
(\isn{lvg0.lvg\_hostK}), the instances of the truth kit at a level
term and the identification of their truth term with the truth term
of the level (\isn{lvg0.lvo\_trcG0g}, \isn{lvg0.lvo\_trc0g},
\isn{lvg0.lvo\_Ttg}), the truth-out handler for a rule-implication
of $\kc U$ (\isn{lvg.lvp\_RIoAg}) and the motive at every number
term (\isn{lvg.tcm\_lvwMg}).  The foundation step is taken from the
theorem \isn{c3x\_tr.tc0\_found}, which is stated in the frame of a
truth kit at any table with the binary constant $\kc U$, in the
place of its instance at the numeral comparison.  Four syntactic
facts about the body of $\Setz$ and two code bridges are proved
again with the host of the comparison as the witness of a locale
premise (\isn{lvg0.tcs\_synR}, \isn{lvg0.tcs\_cS\_eq},
\isn{lvg0.tcs\_cS\_pt}; the statements are those of the facts at
the numeral comparison).  The steps are these.
\begin{enumerate}
\item \emph{Truth-out for $\Setz$ at a level term}
  (\isn{lvg.tc0\_tout\_setg}).  For well-formed terms $u$ and $y$ of
  \rga's language with $y\NN$ derived: if the host derives that the
  truth term $\lvlT{u}$ gives the value $1$ to the code of $\Setz$
  applied to the numeral code of $y$, then the host derives
  $\Setz(y)$.  The proof has the shape of the truth-out transfer of
  \S\ref{app:lvl-open}: the induction on the depth of the evaluation
  (\isn{c3x\_trG.c3x\_DI}), with a walk over the body of $\Setz$ as
  its step (\isn{c3x\_trcG.tc0\_walk\_out}).  At the clause of the
  body that is a rule-implication of $\kc U$, the walk calls the
  truth-out handler \isn{lvg.lvp\_RIoAg}, and the hypothesis of the
  handler at the levels below $u$ is the motive $\lvlM$ at the
  comparison $R$, which the host derives at every number term
  (\isn{lvg.tcm\_lvwMg}).  The term $u$ is any well-formed term.
\item \emph{From membership to $\Setz$}
  (\isn{lvg.tc0\_V\_mem\_setg}).  From the antecedent of $\kc U$ at
  the slots $u$ and $\clp{\cset}{y}$, for a well-formed number term
  $y$, the host derives $\Setz(y)$.  The second conjunct of the
  antecedent is the truth atom $\lvlT{u}\cdot(\clp{\cset}{y})$; the
  code bridge (\isn{lvg0.tcs\_cS\_pt}) rewrites its point as the
  point with the value $1$ at the code of $\Setz$ applied to the
  numeral code of $y$; step~1 concludes.  The accessibility conjunct
  of the antecedent is not used.
\item \emph{The set predicate at a level class}
  (\isn{lvg.tc0\_V\_laneg}).  The introduction of $\Setz$ at a class
  name (\isn{c3x\_tr.tc0\_Set\_intro}) concludes
  $\Setz(\cln{u}{c})$ for well-formed number terms $u$ and $c$ from
  the premise that, at every well-formed context that derives the
  judgments of $\Gamma$ and for every well-formed number term $y$ of
  that context, the antecedent of $\kc U$ at the slots $u$ and
  $\clp{c}{y}$ gives $\Setz(y)$.  At $c = \cset$ the premise is
  step~2.
\item \emph{Foundation in rule form} (\isn{lvg.tc0\_V\_foundg}).
  The theorem \isn{c3x\_tr.tc0\_found} says, for well-formed number
  terms $u$ and $c$ and a table whose constant $\kc U$ has an empty
  bound row: if the host derives $\Setz(\cln{u}{c})$, then it derives
  the rule-implication
  $\ri{\kc U}{u,\, \clp{c}{\cln{u}{c}}}{0 = 1}$.  Its proof is one
  application of the fixed-point rule of the host to $\Setz$.  At
  $c = \cset$ its premise is step~3.
\end{enumerate}

\pfsketch[ of part~3]
(\isn{lvg.tcs\_self\_bot}.)  Let $h$ be the hypothesis
$\lvlT{a}\cdot(\clp{\cset}{\Vl{\bar a}})$.  Five steps at the context
$h, \Gamma$, which is well-formed in the language of the table:
(i)~the numeral $\bar a$ is a number; (ii)~the accessibility law
gives $\Acc_R(\bar a)$; (iii)~the hypothesis gives $h$;
(iv)~the conjunction of (ii) and (iii) is the antecedent of $\kc U$
at the slots $\bar a$ and $\clp{\cset}{\Vl{\bar a}}$
(\isn{rga.lvgAnte\_def}); (v)~part~2 at $u = \bar a$ gives the
rule-implication from that antecedent to $0 = 1$, and rule (E) of
the host (\isn{sri\_host.sri\_ir\_E}) applies it.  No comparison
literal $R\,\bar a\,\bar b$ of two levels occurs in the statement or
in these five steps.  The fact \isn{lvg.tcs\_down} joins the
second conjunct of \isn{lvg.tcm\_mem} at $u = \bar a$, under the
premise that the host derives $R\,\bar a\,\bar b$, with the
statement of part~3 at $a$; its proof repeats the five steps, and
the premise on the comparison is used for the first conjunct only.

\pfsketch[ of part~4]
(\isn{lvg.tcs\_set\_all}.)  The rule of the host that introduces a
universal quantifier (\isn{kS.sgv\_wpI\_allW}) asks, at every
well-formed context $\Delta$ that derives what $\Gamma$ derives and
every well-formed term $w$ that
$\Delta$ derives to be a number, the body at $w$.  The body of the
sentence at $w$ is $\Setz(\Vl{w})$, since the body of $\Setz$ and the
code $\cset$ are closed, and part~1 at $u = w$
(\isn{lvg.tc0\_V\_laneg}) derives it at $\Delta$.  Part~1 has no
premise on the comparison, so the sentence has no guard and its
proof uses no law beyond those of the locale.

The instances at the notation order are by \isn{rga.lcd\_lvg}:
\isn{rga.tcs\_set\_all\_cnf} is part~4, with a quantifier that ranges
over every number, a code or not;
\isn{rga.tcs\_set\_cnf} is part~1 at the numeral $\bar b$ of any
number $b$, and \isn{rga.tcs\_set\_om} and \isn{rga.tcs\_set\_om1}
are \isn{rga.tcs\_set\_cnf} at the two codes.  The fact
\isn{rga.tcs\_found\_om} is part~2 at the numeral of $\cdn{\omega}$,
at the context extended by the antecedent, followed by rule (E).
The control \isn{rga.tcs\_y2\_not\_set\_cnf} is an instance of a tag
test (\isn{c3x\_tr.tc0\_Set\_tag}): from $\Setz(y)$, for a term $y$
that \rga refutes to be $0$ and refutes to be a class name of number
terms, the host derives $0 = 1$.  The term is
\isastmt{tc0-y2-def}
\vp{classical}
The fact \isn{rga.tcs\_y2\_underiv} follows from the control at the
empty context by \isn{rga.lcd\_consistent0}.

\vp{classical}
The development checks the session of these facts
(\isn{SIGA\_TC0\_Set}) against explicit forms of the statements and
against lists of names.  The four general facts of parts~1 and~2 in
the sketch above, the two general facts of \cref{prop:classall},
\isn{lvg.tcs\_down}, the instances of these facts and
\isn{rga.tcs\_noncode\_lt\_om} are compared
with statements written out in the check theory, and the facts
proved again are compared with the facts at the numeral comparison
that they restate; \isn{lvg.tcs\_self\_bot} and the two facts of
the control are compared with written statements as well, and the
cone of \isn{lvg.tcs\_self\_bot} holds no name on the list and none of
\isn{lvg.tcm\_mem}, the code bridge \isn{c3x\_trc.tc0\_tin\_cxc} and
\isn{lvg0.lcx\_incl}.  The four
general facts of the sketch above, instantiated at the numeral
comparison, are compared with the four facts of the session
\isn{SIGA\_TC0} that they follow.  The check has a list of names: the
laws at the numeral comparison (\isn{rga.lvg0\_num} among them), the
host at the numeral comparison, the four syntactic facts about the
body of $\Setz$ that are proved with that host as the witness of a
locale premise, the two code bridges of the session \isn{SIGA\_TC0}
(\isn{rga.tc0\_cS\_pt} is one of the two), the facts at
the numeral comparison that the four general facts replace, the laws
at the codes, the membership fact \isn{lvg.tcm\_mem}, the decidedness
fact \isn{lvgb.lg\_B\_num}, the case split over the levels, the
facts at closed levels and the soundness facts that the check
names.  The four general facts of parts~1 and~2 and the facts proved
again depend on no name on that list; the test is on the full cones,
that is, on every named fact that a proof depends on through any
chain of citations.  The full cones of
\isn{lvg.tcs\_mem\_all}, \isn{lvg.tcs\_mem\_allG} and
\isn{lvg.tcs\_down} hold \isn{lvg.tcm\_mem} and, of the names at the
numeral comparison on the list, exactly these: the law
\isn{rga.lvg0\_num}, the host at the numeral comparison, the four
syntactic facts and the two code bridges.  These names enter through
\isn{lvg.tcm\_mem}, by the route that the preceding paragraph
describes: the host at the numeral comparison is the witness of the
locale premise of the four syntactic facts, and that host is the one
named fact through which \isn{rga.lvg0\_num} is reached.  With the
cones stopped at the four syntactic facts, no law at the numeral
comparison, no fact that the general facts replace, no law at the
codes, no case split, no fact at a closed level and no soundness
fact on the list is hit.  A filter on names finds no
soundness theorem and no consistency theorem under the general facts
of parts~1 and~2, the facts of \cref{prop:classall},
\isn{lvg.tcs\_down} and their instances.  The limits of the three
propositions are stated with them in \S\ref{sec:classes}.

\paragraph{Facts taken from other developments.}
The proofs of this section are not transcribed here, and neither
are those of the following facts, which the section cites with
their statements: soundness and consistency of the host at a valued
package (\cref{thm:sound}; \isn{sgf\_hostv.sgf\_consistent}); the
generic second incompleteness theorem (\isn{g2t.hg2\_goedel2}: under
its obligations on a checker and a calculus, and the premise that
the calculus does not derive $0 = 1$, the calculus does not derive
the consistency sentence of the checker); the reading of a detector
list at an index interface
(\isn{sri\_tab\_re.c3x\_hostLG\_iff\_bnd}) and the passage from such
a reading to faithfulness (\isn{c3x\_chkD.c3x\_faithfulD}); the
truth kit with its step lemma, its ground induction and its depth
induction; accessibility of every number in the order of the
numbers (\isn{sgf\_host.sc\_acc\_num}: at every context well-formed
in the extended language, $\Gamma \vdash z\NN$, for a term $z$ of \rga's language, implies
$\Gamma \vdash \Acc_{\ltn}(z)$); and from \rga, transitivity and
decidedness of the comparison $\ltn$ and the refutation of
$S\,0 = 0$.

\subsubsection{What is not shown}

\begin{itemize}
\item The numbers $a$, $b$, $c$ and $n$ of this section are
  quantified in HOL. No consistency sentence that quantifies over
  the level is defined, and no sentence of a host quantifies over the
  level of a consistency sentence.
\item \Cref{thm:lane} concerns the one family of sentences
  $\Cona a$. Nothing is shown about other consistency sentences of
  a bounded host, built from other checkers or codings, or about
  $\Cona a$ from hypotheses. Part~1 of the theorem does not say that
  the host at $\Ba b$ is consistent; that is \cref{lem:lvn}, which
  is classical.
\item Between two bounds the development states the inclusion
  \isn{rga.lvn\_incl\_le} and the facts about the named sentences
  ($\Cona a$, $\Tin_b$, $\Tout_b$), and no other relation.
\item \Cref{thm:open} is at the empty bound list, at one level on
  both sides of each sentence, and at points that are codes of
  numerals. Nothing is derived that moves truth between two
  different open levels. At a nonempty bound list, the second part
  of the proof has the further hypothesis named there, and no fact
  of the development derives or refutes $\Tin$ or $\Tout$ at such a
  bound list. Part~2 of \cref{prop:openB} is therefore a
  conditional whose premise is not known to hold at any nonempty
  bound list.
\item The interderivability of $\Tin$ and $\Tout$ with the forms
  that omit the conjunct $\Acc_{\ltn}(w)$ is argued in the working
  notes and is not a mechanized fact. The development has the
  transfers as derived rules at a number term $w$ at the empty
  bound list (\isn{rga.lvw\_TIN\_lv}, \isn{rga.lvw\_TOUT\_lv}),
  where the accessibility conjunct is supplied by
  \isn{sgf\_host.sc\_acc\_num}.
\item No embedding between the bounded hosts and the family
  $\Tn n$ is shown.
\item At the notation order (\S\ref{app:lvl-cnf}) the statements
  are those about the sentences $\Conc a$, the inclusion between
  bounds, the two laws named there, the induction along the order
  (\isn{rga.lcd\_ind}), the two sentences of \cref{thm:open} at codes
  and the three statements about
  level classes at the unbounded host
  (\cref{prop:classmem,prop:classall,prop:classset}), with the limits
  stated at those propositions.  The numbers remain
  quantified in HOL; in the sentence of \cref{prop:classall} a
  quantifier of the host binds the lower level, and in the sentence
  of part~4 of \cref{prop:classset} a quantifier of the host binds
  the level of the class;
  the two sentences of \cref{thm:open} are proved at every comparison
  term with the laws of the parametric layer (\isn{lvg.lvw\_Sing},
  \isn{lvg.lvw\_Soutg}), and their instances at the comparison of
  codes are \isn{rga.lcd\_Sin} and \isn{rga.lcd\_Sout}, by
  \isn{rga.lcd\_lvg} at every context that is well-formed in the
  language of the table; the first part of
  \cref{prop:openB} has a counterpart at codes
  (\isn{rga.lcd\_SinB\_B}, \isn{rga.lcd\_SoutB\_B}), the same
  gate-point forms as at the numerals, used nowhere in the paper;
  nothing is shown
  about the order type of the notation order, and no instance of the
  parametric layer at another notation order is stated.
\end{itemize}

\providecommand{\dectr}{\tau}                               %
\providecommand{\deciota}[1]{\iota_{#1}}                    %
\providecommand{\decn}{\nu}                                 %
\providecommand{\decent}{\mathrel{\vdash_{\!*}}}            %
\providecommand{\decsat}{\mathrel{\vdash^{\mathrm s}}}      %
\providecommand{\decG}[1]{\langle #1\rangle}                %

\subsection{Decided antecedents}
\label{app:dec}

This section proves the results of \S\ref{sec:decided}:
\cref{thm:decided}, \cref{cor:notdecided}, \cref{thm:eqgiv} and
\cref{thm:saturated}.  All statements are classical: they are
theorems of HOL about the derivability relations of the host, of
\iga and of extensions of \iga.  The derivations that occur are
derivations in a \emph{target calculus}, displayed as numbered
lines.

The proofs of \cref{thm:decided,thm:saturated} have the same plan.
A translation maps the extended language into \rga's language and
is the identity on \rga's language.  An induction over the proof
lists of the host shows that the translation of every judgment is a
judgment of the target calculus.  The translation of rule (E) is a derived rule of the target, the
translation of rule (I) holds for the target at a decided
antecedent, and the
fixed-point rule of the host becomes \iga's fixed-point rule of the
target.  The two theorems differ in the translation and in the
fixed-point rule that the translation can carry.

\subsubsection{Definitions}
\label{app:dec-defs}

A table has \emph{\rga antecedents} (locale \isn{sdt\_tab}, the
table conditions and one more assumption, \isn{sdt\_tab.sdt\_ante\_rga})
when for every constant $\kc k$ and all slots $\vec t$ of the right
number: if every $t_i$ is a well-formed term of \rga, then so is
$\ante(\kc k, \vec t\,)$.

A \emph{target calculus} is a relation $\Gamma \decent c$ between
contexts and terms of \rga that satisfies the closure conditions of
the rules of \rga (locale \isn{gcalc}); a \emph{target with \iga's
fixed-point rule} satisfies in addition the closure condition of
that rule (locale \isn{gcalc\_gfix}, as in \S\ref{app:veb-kit}).
\iga's entailment is a target with \iga's fixed-point rule
(\isn{rga.sdt\_gi\_gfix}), and so are \iga extended by the bivalence
rule for an accessibility atom (\isn{rga.sdq\_giv\_gfix}) and \iga
extended by bivalence of the truth term.

A target $\decent$ \emph{decides} the table
(\isn{sri\_tab.sdt\_decided\_def}) when for every constant $\kc k$,
every context $\Gamma$ and all slots $\vec t$ of the right number,
\[
  \Gamma \decent t_i\NN \ \text{ for all } i
  \quad\text{implies}\quad
  \Gamma \decent \ante(\kc k, \vec t\,)\BB .
\]
It decides the table \emph{at well-formed contexts}
(\isn{sri\_tab.sdt\_decidedW\_def}) when this holds for every
well-formed context $\Gamma$ of \rga.  The first condition implies
the second (\isn{sri\_tab.sdt\_decidedW\_of\_decided}).
\Cref{def:decides} is the case where $\decent$ is $\igad$.

The \emph{restricted grammar} (\isn{sri\_tab.sgf\_posR}, \isn{sri\_tab.sgf\_negR}) is
the extended positivity grammar of \S\ref{sec:gfix} without its
clause for the rule-implication.  Its clauses are: a term in which
the recursion variable is not free; the recursion variable applied
to a slot term; disjunction; negation, which exchanges the positive
and the negative grammar; and the universal.  A slot term is a
well-formed term of \rga in which the recursion variable is not
free (\isn{rga.sgf\_slot\_wft}, \isn{rga.sgf\_slot\_nfree}).  The
restricted grammar is \iga's positivity grammar
(\isn{sri\_tab.sgf\_pos\_noRI\_iff}, with \isn{rga.sgv\_posP\_iff}).  The
\emph{restricted fixed-point rule} (\isn{sri\_tab.sdt\_gfixR}, one
introduction rule \isn{sri\_tab.sdt\_gfixRI}) is the fixed-point
rule of \S\ref{sec:gfix} with the body in the restricted grammar;
its body and its motive are terms of the extended language.  The
\emph{restricted host} at a table and a bound list $B$ is the host
with this rule as its extra rule (locale \isn{sdt\_hostR});
$\Gamma \hstrb{T}{B} c$ is its entailment.  Every judgment of the
restricted host is a judgment of the host with the full fixed-point
rule (\isn{sdt\_hostR.sdt\_hostR\_incl\_full}).

\subsubsection{The translation}
\label{app:dec-tr}

Fix a table with \rga antecedents.  For a constant $\kc k$ of arity
$n$ let
\[
  \deciota{\kc k} \;\equiv\;
  \lambda x_1 \ldots x_n\, y.\ \neg\,\ante(\kc k, x_1, \ldots, x_n) \vee y
  \qquad(\isn{sri\_tab.sdt\_iota}),
\]
a closed, well-formed term of \rga (\isn{sdt\_tab.sdt\_iota\_closed},
\isn{sdt\_tab.sdt\_iota\_wft}).  The translation $\dectr$
(\isn{sri\_tab.sdt\_tr}) replaces every occurrence of a table
constant $\kc k$ in a term by $\deciota{\kc k}$ and changes nothing
else; $\dectr\Gamma$ translates every member of a context
(\isn{sri\_tab.sdt\_trS}).  Recall that
$\ri{\kc k}{\vec t}{b}$ is the constant applied to the slots and
then to the consequent.

\begin{lem}[the laws of the translation;
\isn{sri\_tab.sdt\_tr\_wft}, \isn{sdt\_tab.sdt\_tr\_wftx},
\isn{sdt\_tab.sdt\_tr\_subf}, \isn{sdt\_tab.sdt\_tr\_sub1},
\isn{sdt\_tab.sdt\_tr\_bsub}, \isn{sdt\_tab.sdt\_tr\_lift},
\isn{sdt\_tab.sdt\_tr\_free}, \isn{sdt\_tab.sdt\_tr\_hstepx},
\isn{sdt\_tab.sdt\_tr\_ante}, \isn{sri\_tab.sdt\_tr\_F},
\isn{sdt\_tab.sdt\_spine\_conv}]
\label{lem:dec-tr}
\vp{classical}
\begin{enumerate}
\item $\dectr t = t$ for every well-formed term $t$ of \rga, and
  $\dectr\Gamma = \Gamma$ for every well-formed context of \rga.
\item If $t$ is well-formed in the extended language, then
  $\dectr t$ is a well-formed term of \rga; the same for contexts.
\item $\dectr$ commutes with substitution, in each form in which
  the rules use substitution, and with the lifting of variables:
  $\dectr(\sigma t) = (\dectr \circ \sigma)(\dectr t)$.  A variable
  that is not free in $t$ is not free in $\dectr t$.
\item If $c$ reduces to $c'$ by one head step of the extended
  language, then $\dectr c$ reduces to $\dectr c'$ by one head step
  of \rga.
\item $\dectr(\ante(\kc k, \vec t\,)) = \ante(\kc k, \dectr\vec t\,)$.
\item $\dectr(\ri{\kc k}{\vec t}{b})$ is $\deciota{\kc k}$ applied
  to $\dectr t_1, \ldots, \dectr t_n$ and then to $\dectr b$.
\item \emph{The spine law.}  For well-formed terms $\vec u$, $b$ of
  \rga, the term $\deciota{\kc k}$ applied to $\vec u$ and then to
  $b$ reduces by head steps to
  $\neg\,\ante(\kc k, \vec u\,) \vee b$.
\end{enumerate}
\end{lem}

\paragraph{Proof.}
(1), (2), (3) and (6) are inductions on terms.  (3) holds without
a side condition because $\deciota{\kc k}$ is closed: a
substitution does not change it.  (4) is an induction on the head
step; a table constant is no redex, and the head steps of the
extended language are those of \rga read on the larger language.
(5) follows from (3) and the table condition that antecedents
commute with substitution, at the antecedent of a template of
variables (\isn{sri\_tab.sdt\_tmpl}).  (7) is $n + 1$ beta steps,
with the same table condition to identify the result.  These proofs
are syntactic bookkeeping and are not transcribed.
\qed

\subsubsection{The table rules under the translation}
\label{app:dec-rules}

By \cref{lem:dec-tr}(6) and~(7) the translation of a
rule-implication is a term that converts, in a target calculus, to
``not the antecedent, or the consequent''.  The rows of a target
that the next two derivations use are these.
\begin{center}
\small
\begin{tabular}{@{}lll@{}}
\toprule
name & rule & Isabelle name\\
\midrule
(hyp) & $c, \Gamma \decent c$ & \isn{ir\_hyp}\\
(dec) & from $\Gamma \decent a\BB$ infer $\Gamma \decent a \vee \neg a$
  & \isn{ir\_boolE}\\
($\vee$I) & from $\Gamma \decent a$ infer $\Gamma \decent a \vee b$;
  from $\Gamma \decent b$ infer $\Gamma \decent a \vee b$
  & \isn{ir\_disjI1}, \isn{ir\_disjI2}\\
($\vee$E) & from $\Gamma \decent a \vee b$,
  $a, \Gamma \decent c$ and $b, \Gamma \decent c$ infer
  $\Gamma \decent c$ & \isn{ir\_disjE1}\\
(expl) & from $\Gamma \decent \neg a$ and $\Gamma \decent a$ infer
  $\Gamma \decent c$ & \isn{ir\_negE}\\
(conv) & conversion along head steps, in both directions
  & \isn{gcalc.sdt\_conv\_rt}, \isn{gcalc.sdt\_convE\_rt}\\
\bottomrule
\end{tabular}
\end{center}

\begin{lem}[rule (I) under the translation;
\isn{sdt\_tab.sdt\_I\_tr}]
\label{lem:dec-I}
\vp{classical; an admissible rule of every target calculus that decides the table}
Let $\vec u$ and $b$ be well-formed terms of \rga, $\vec u$ of the
length of the arity of $\kc k$, and write
$A \equiv \ante(\kc k, \vec u\,)$.  From $\Gamma \decent u_i\NN$ for
every $i$ and $A, \Gamma \decent b$ infer
$\Gamma \decent \deciota{\kc k}\,\vec u\,b$.
\end{lem}

\paragraph{Proof.}
\begin{center}
\small
\begin{tabular}{@{}rlll@{}}
\toprule
 & judgment & rule & from\\
\midrule
1 & $\Gamma \decent A\BB$ & the target decides the table &
    the slot premises\\
2 & $\Gamma \decent A \vee \neg A$ & (dec) & 1\\
3 & $A, \Gamma \decent \neg A \vee b$ & ($\vee$I), right &
    the premise $A, \Gamma \decent b$\\
4 & $\neg A, \Gamma \decent \neg A \vee b$ & (hyp), ($\vee$I), left & \\
5 & $\Gamma \decent \neg A \vee b$ & ($\vee$E) & 2, 3, 4\\
6 & $\Gamma \decent \deciota{\kc k}\,\vec u\,b$ &
    (conv), the spine law & 5\\
\bottomrule
\end{tabular}
\end{center}
The term $A$ is a well-formed term of \rga because the table has
\rga antecedents; this is the side condition of lines~3 and~4.
Line~1 is the only use of the hypothesis that the target decides
the table.
\qed

\begin{lem}[rule (E) under the translation;
\isn{sdt\_tab.sdt\_E\_tr}]
\label{lem:dec-E}
\vp{classical; an admissible rule of every target calculus}
With $\vec u$, $b$ and $A$ as in \cref{lem:dec-I}: from
$\Gamma \decent \deciota{\kc k}\,\vec u\,b$ and $\Gamma \decent A$
infer $\Gamma \decent b$.
\end{lem}

\paragraph{Proof.}
\begin{center}
\small
\begin{tabular}{@{}rlll@{}}
\toprule
 & judgment & rule & from\\
\midrule
1 & $\Gamma \decent \neg A \vee b$ & (conv), the spine law &
    the first premise\\
2 & $\neg A, \Gamma \decent b$ & (expl) &
    (hyp) and the weakened second premise\\
3 & $b, \Gamma \decent b$ & (hyp) & \\
4 & $\Gamma \decent b$ & ($\vee$E) & 1, 2, 3\\
\bottomrule
\end{tabular}
\end{center}
No decidedness is used.
\qed

\subsubsection{The induction over proof lists}
\label{app:dec-into}

\begin{lem}[the generic induction; \isn{sri\_host.sdt\_host\_into}]
\label{lem:dec-into}
\vp{classical}
Let a host be given, with any extra rule $X$ and any bound list.
Let $J$ be a relation between contexts and terms of the extended
language such that
\begin{enumerate}
\item $J$ satisfies the closure conditions of the rules of \rga
  read on the extended language, of the twelve restated rows and of
  number induction (locale \isn{gcalc\_sig\_nind} at the
  well-formedness predicate and the head step of the extended
  language);
\item $J$ is closed under rule (I) \emph{without} its bound
  premises: from $J(\Gamma, t_i\NN)$ for every slot and
  $J(\ante(\kc k, \vec t\,), \Gamma;\ b)$ infer
  $J(\Gamma, \ri{\kc k}{\vec t}{b})$;
\item $J$ is closed under rule (E);
\item for every step of the extra rule $X$ whose premises lie in a
  valid proof list all of whose judgments are in $J$, the
  conclusion is in $J$.
\end{enumerate}
Then every judgment of every valid proof list of the host is in
$J$.
\end{lem}

\paragraph{Proof.}
By induction on the proof list.  The last step is a step of one of
the six disjuncts of the host's step relation (\S\ref{sec:host}): a
row of \rga, one of the twelve restated rows, number induction,
rule (I) with the bound premises of the bound list, rule (E), or
the extra rule.  Each row of \rga and each restated row is the
closure condition of the same name in (1), applied to the
induction hypothesis at the premises of the row; this is one case
per row and bookkeeping.  A step of rule (I) has the slot premises,
the premise under the antecedent, and the bound premises; the
induction hypothesis at the first two groups and (2) give the
conclusion, and the bound premises are not used.  Rule (E) is (3),
and the extra rule is (4).
\qed

\medskip
The \emph{pullback} of a target $\decent$ along the translation
(\isn{sdt\_tab.sdt\_pull}) is the relation
\[
  J_{\decent}(\Gamma, c)
  \quad\text{if and only if}\quad
  \dectr\Gamma \decent \dectr c
  \ \text{ and } c \text{ is well-formed in the extended language}.
\]

\begin{lem}[Theorem~A and Theorem~B of the mechanization;
\isn{sdt\_host.sdt\_embed}, \isn{sdt\_tab.sdt\_tr\_posR},
\isn{sdt\_hostR.sdt\_embedR}]
\label{lem:dec-embed}
\vp{classical}
Fix a table with \rga antecedents and a bound list.
\begin{enumerate}
\item (\isn{sdt\_host.sdt\_embed}) Let $\decent$ be a target
  calculus that decides the table, and let the host have an extra
  rule $X$ such that the translation of the conclusion of every
  step of $X$ is derivable in $\decent$ whenever the translations
  of the judgments of the valid list before the step are.  Then for
  every judgment $\Gamma \vdash c$ of the host,
  $\dectr\Gamma \decent \dectr c$.
\item (\isn{sdt\_tab.sdt\_tr\_posR}) If a term is in the positive
  restricted grammar for a recursion variable, then so is its
  translation; the same for the negative restricted grammar.
\item (\isn{sdt\_hostR.sdt\_embedR}) Let $\decent$ be a target
  with \iga's fixed-point rule that decides the table.  Then for
  every judgment $\Gamma \hstrb{T}{B} c$ of the restricted host,
  $\dectr\Gamma \decent \dectr c$.
\end{enumerate}
\end{lem}

\paragraph{Proof.}
(1) Apply \cref{lem:dec-into} to the pullback $J_{\decent}$.
Condition~(1) of that lemma holds for the pullback
(\isn{sdt\_tab.sdt\_pull\_gcalc}): each rule read on the extended
language is carried by $\dectr$ to the rule of the same name of
$\decent$.  The substitution rows use \cref{lem:dec-tr}(3), the
four conversion rows use \cref{lem:dec-tr}(4), and the side
conditions ``well-formed in the extended language'' become
``well-formed in \rga'' by \cref{lem:dec-tr}(2).  Condition~(2) is
\cref{lem:dec-I} at $\vec u := \dectr\vec t$ and $b := \dectr b$,
through \cref{lem:dec-tr}(5) and~(6): the context of the premise
under the antecedent translates to
$\ante(\kc k, \dectr\vec t\,), \dectr\Gamma$.  Condition~(3) is
\cref{lem:dec-E} in the same way.  Condition~(4) is the hypothesis
on $X$.

(2) By simultaneous induction on the two grammars.  In the clause
for the recursion variable applied to a slot term $u$, the slot
term is a well-formed term of \rga, so
$\dectr(X \cdot u) = X \cdot u$ by \cref{lem:dec-tr}(1), and the
clause applies again.  The clauses ``the recursion variable is not
free'' use the last sentence of \cref{lem:dec-tr}(3).  The clauses
for disjunction, negation and the universal commute with $\dectr$.

(3) By (1), it suffices to check the hypothesis on the extra rule
for the restricted fixed-point rule.  A step of that rule has a
body $\Phi$ in the restricted grammar, a motive $c$, a point $x$
and the three premises
\[
  \Gamma \vdash G_\Phi \cdot x,
  \qquad
  i\NN,\ \Phi[\lambda c](i),\ \Gamma \vdash c(i),
  \qquad
  \Gamma \vdash x\NN,
\]
with the conclusion $\Gamma \vdash c(x)$.  By (2) and the identity
of the restricted grammar with \iga's grammar, $\dectr\Phi$ is a
well-formed body of \rga in \iga's grammar.  The translation
commutes with the fixed point and with the instance of the body at
a motive: $\dectr(G_\Phi) = G_{\dectr\Phi}$
(\isn{sdt\_tab.sdt\_tr\_trmGfix}) and
$\dectr(\Phi[\lambda c]) = (\dectr\Phi)[\lambda\,\dectr c]$
(\isn{sdt\_tab.sdt\_tr\_rasub}).  So the translations of the three
premises are the premises of \iga's fixed-point rule in $\decent$
at the body $\dectr\Phi$, the motive $\dectr c$ and the point
$\dectr x$; the freshness conditions on $i$ are preserved by
\cref{lem:dec-tr}(3).  The rule gives
$\dectr\Gamma \decent (\dectr c)(\dectr x)$, which is
$\dectr(c(x))$.
\qed

\medskip
Part~(2) is about the restricted grammar only.  At a body of the
full grammar that contains a rule-implication whose consequent
mentions the recursion variable, the translation of the
rule-implication is the closed term $\deciota{\kc k}$ applied to
arguments, the last of which contains the recursion variable.
\iga's grammar has no clause for such a term; the term converts to
a term of the grammar, and it is not one.  This is the reason why
\cref{thm:decided} is stated for the restricted host, and it is the
problem that the translation of \S\ref{app:dec-sat} addresses.

\subsubsection{Well-formed contexts: the guarded target}
\label{app:dec-guard}

\Cref{lem:dec-embed} asks that the target decide the table at every
context.  \Cref{thm:decided} assumes this only at well-formed
contexts of \rga.  The mechanization passes from one to the other
by a change of the target.  For a target $\decent$, its
\emph{guarded target} (\isn{rga\_syntax.sdt\_guard}) is
\[
  \Gamma \decG{\decent} c
  \quad\text{if and only if}\quad
  (\Gamma \text{ well-formed in \rga implies } \Gamma \decent c)
  \ \text{ and } c \text{ is a well-formed term of \rga}.
\]

\begin{lem}[\isn{gcalc.sdt\_guard\_gcalc},
\isn{gcalc\_gfix.sdt\_guard\_gcalc\_gfix},
\isn{sdt\_tab.sdt\_decided\_guard},
\isn{sdt\_hostR.sdt\_embedR\_langW}]
\label{lem:dec-guard}
\vp{classical}
\begin{enumerate}
\item The guarded target of a target calculus is a target calculus,
  and the guarded target of a target with \iga's fixed-point rule
  is one.
\item If a target calculus decides a table with \rga antecedents at
  well-formed contexts, then its guarded target decides the table.
\item Let $\decent$ be a target with \iga's fixed-point rule that
  decides the table at well-formed contexts.  If
  $\Gamma \hstrb{T}{B} c$ with $\Gamma$ a well-formed context and
  $c$ a well-formed term of \rga, then $\Gamma \decent c$.
\end{enumerate}
\end{lem}

\paragraph{Proof.}
(1) Each closure condition is checked under the hypothesis that
the context of its conclusion is well-formed.  The contexts of the
premises of a rule arise from that context by adding formulas that
are well-formed terms of \rga, by the second conjunct of the
guarded premises or by the side conditions of the rule; so they
are well-formed, the premises give judgments of $\decent$, and the
rule of $\decent$ applies.  The conclusion of each rule is a
well-formed term of \rga.  This is one check per rule and
bookkeeping.

(2) Let $\Gamma \decG{\decent} t_i\NN$ for every slot.  Each $t_i$
is a well-formed term of \rga, so $\ante(\kc k, \vec t\,)\BB$ is
one, because the table has \rga antecedents.  If $\Gamma$ is
well-formed, then $\Gamma \decent t_i\NN$ for every $i$, and the
hypothesis gives $\Gamma \decent \ante(\kc k, \vec t\,)\BB$.

(3) By (1) and (2), \cref{lem:dec-embed}(3) applies to the guarded
target and gives $\dectr\Gamma \decG{\decent} \dectr c$.  By
\cref{lem:dec-tr}(1), $\dectr\Gamma = \Gamma$ and $\dectr c = c$.
Since $\Gamma$ is well-formed, the first conjunct of the guarded
judgment is $\Gamma \decent c$.
\qed

\medskip
The body's proof idea for \cref{thm:decided} does not mention the
guarded target.  It describes the argument for a target that
decides the table at every context
(\isn{rga.sdt\_iga\_eqR}); the form at well-formed contexts
(\isn{rga.sdt\_iga\_eqRW}), which is the one the theorem states, is
the same argument at the guarded target.

\subsubsection{The converse inclusion}
\label{app:dec-conv}

\begin{lem}[\isn{sdt\_hostR.sdt\_hostG},
\isn{rga.sdt\_iga\_incl\_tabR}]
\label{lem:dec-conv}
\vp{classical}
At every table with \rga antecedents and every bound list, the
restricted host is a generic host in the sense of
\S\ref{app:veb-iface}, and every judgment of \iga, at every
context, is a judgment of the restricted host.
\end{lem}

\paragraph{Proof.}
The restricted fixed-point rule is a rule of the restricted host
(\isn{sdt\_hostR.sdt\_ir\_gfixR}).  A body in \iga's grammar is a
body of the restricted grammar, because the two grammars are the
same.  So the entailment of the restricted host is closed under
\iga's fixed-point rule at bodies of \iga's grammar and motives of
the extended language: this is the one assumption of the generic
host.  \Cref{lem:veb-iface}(3) gives the inclusion.
\qed

\medskip
The body's proof idea says that the converse inclusion ``holds as
in \cref{thm:empty}''.  The mechanized converse is
\cref{lem:dec-conv}, through the embedding theorem
\isn{gcalc\_gfix.gi\_embed} at the restricted entailment of the
restricted host; it does not pass through the host at the empty
table.

\subsubsection{Proof of \cref{thm:decided}}
\label{app:dec-thm}

\medskip
\noindent\textbf{\Cref{thm:decided}} (\isn{rga.sdt\_iga\_eqRW};
under the hypothesis that \iga decides the table at every context,
\isn{rga.sdt\_iga\_eqR}).
\vp{classical}
\emph{Let $T$ be a table with \rga antecedents that \iga decides at
well-formed contexts.  Then at every bound list $B$, for every
well-formed context $\Gamma$ of \rga and every well-formed term $c$
of \rga: $\Gamma \hstrb{T}{B} c$ if and only if $\Gamma \igad c$.}

\paragraph{Proof.}
From left to right: \iga's entailment is a target with \iga's
fixed-point rule, and \cref{lem:dec-guard}(3) at this target is the
claim (\isn{rga.sdt\_embedR\_iga\_langW}).  From right to left:
\cref{lem:dec-conv}.  The bound list is arbitrary in both
directions: the first direction does not use the bound premises of
rule (I), and the second direction uses no table rule.
\qed

\subsubsection{Proof of \cref{cor:notdecided}}
\label{app:dec-notdec}

\begin{lem}[\isn{rga.sdt\_not\_decided\_of\_sep},
\isn{rga.sdt\_not\_decidedW\_of\_sep}]
\label{lem:dec-sep}
\vp{classical}
Let $T$ be a table with \rga antecedents, $B$ a bound list and $c$
a well-formed term of \rga.  If $\emptyset \hstrb{T}{B} c$ and
$\emptyset \nigad c$, then \iga does not decide $T$ at well-formed
contexts, and so does not decide $T$.
\end{lem}

\paragraph{Proof.}
If \iga decided $T$ at well-formed contexts, the left-to-right
direction of \cref{thm:decided} at the empty context would give
$\emptyset \igad c$.  The second claim is the contrapositive of
``deciding implies deciding at well-formed contexts''; the
mechanization proves it separately from the form of
\cref{lem:dec-embed}(3) for targets that decide the table at every
context.
\qed

\medskip
\noindent\textbf{\Cref{cor:notdecided}}
(part~1: \isn{rga.sdt\_T1R\_WF}, \isn{rga.sdt\_c3R\_ConIGA};
part~2: \isn{gi.gi\_not\_WF\_gamma0}, \isn{rga.gi\_goedel2\_ConIGA};
part~3: \isn{rga.sdt\_vacc\_table\_not\_decided\_sep},
\isn{rga.sdt\_vacc\_table\_not\_decidedW\_sep},
\isn{rga.sdt\_c3\_table\_not\_decided},
\isn{rga.sdt\_c3\_table\_not\_decidedW}).
\vp{part~1 derived, in the restricted hosts at $\Tv$ and $\Ttr$;
parts~2 and~3 classical}
\emph{(1) $\emptyset \hstr{\Tv} \WF(\ltv)$ and
$\emptyset \hstr{\Ttr} \ConIGA$.  (2) \iga derives neither sentence
from no hypothesis.  (3) \iga decides neither table, and decides
neither at well-formed contexts.}

\paragraph{Proof.}
(1) Both tables have \rga antecedents (\isn{rga.sdt\_tab\_vacc},
\isn{rga.sdt\_tab\_c3}).  The restricted host at $\Tv$ with the
empty bound list is a generic host (\cref{lem:dec-conv}) with the
constant $\kc V$ (\isn{rga.sdt\_T1R}), so \cref{lem:veb-wf} applies
to it.  The derivation of $\ConIGA$ is likewise proved for every
generic host with the two constants of $\Ttr$ and their antecedents
(a locale \isn{c3\_exG}; conclusion \isn{c3\_exG.c3\_ConIGA}), and
the restricted host at $\Ttr$ is an instance
(\isn{rga.sdt\_c3R}).  That derivation belongs to the proof of
\cref{thm:conIGA} (\S\ref{app:tr-conIGA}) and is not repeated here.

(2) The first sentence is part~2 of \cref{thm:veblen}
(\S\ref{app:veb-part2}).  The second is the second incompleteness
theorem for \iga, a theorem of the development of G\"odel's
theorems for these systems; it is imported, and its proof is not
transcribed.

(3) \Cref{lem:dec-sep} at the two sentences, which are well-formed
terms of \rga (\isn{rga.sdt\_wft\_WF}, \isn{rga.adi\_wft\_ConIGA}).
This yields the four facts for the two tables
(\isn{rga.sdt\_vacc\_table\_not\_decided\_sep} and
\isn{rga.sdt\_vacc\_table\_not\_decidedW\_sep} at $\Tv$;
\isn{rga.sdt\_c3\_table\_not\_decided} and
\isn{rga.sdt\_c3\_table\_not\_decidedW} at $\Ttr$).
\qed

\medskip
A further fact,
\isn{rga.sdt\_vacc\_table\_not\_decided}, states the same as
\isn{rga.sdt\_vacc\_table\_not\_decided\_sep}, and its mechanized
proof is a different one that does not use part~1; it is the
conclusion of the next lemma.

\begin{lem}[\isn{gi.sdt\_dec\_vacc\_AccBiv},
\isn{gi.sdt\_vacc\_not\_decided},
\isn{rga.sdt\_vacc\_table\_not\_decided}]
\label{lem:dec-vacc}
\vp{classical}
If \iga derived $(\Acc_{\ltv}\cdot d)\BB$ from $d\NN$ at every
well-formed context, then \iga's entailment would be closed under
the bivalence rule for $\Acc_{\ltv}$ at well-formed contexts.  It
is not (\isn{gi.gi\_not\_AccBiv}, imported).  Hence \iga does not
decide the Veblen table.
\end{lem}

\paragraph{Proof.}
Let $\Delta$ be well-formed with $\Delta \igad d\NN$ and
$\Acc_{\ltv}\cdot d, \Delta \igad X$, and write
$A \equiv \Acc_{\ltv}\cdot d$.  Lines~1 to~5 of the derivation in
\cref{lem:dec-I}, with $X$ for $b$ and the assumed decision for
line~1, derive $\Delta \igad \neg A \vee X$.  This is the conclusion
of the bivalence rule.  The decision of the Veblen table by \iga at
a slot $d$ is the assumed derivation, at every context, hence at
every well-formed one.
\qed

\medskip
The imported fact \isn{gi.gi\_not\_AccBiv} is itself derived, in
the \iga development, from part~2 of \cref{thm:veblen} and the
conditional theorem of \S\ref{app:veb-factor}.  So both routes to
``\iga does not decide $\Tv$'' rest on part~2 of
\cref{thm:veblen}; the route through \cref{lem:dec-vacc} uses no
derivation in a host.  The word ``hence'' in part~3 of the
corollary describes the route through \cref{lem:dec-sep}.

\subsubsection{Proof of \cref{thm:eqgiv}}
\label{app:dec-eqgiv}

\begin{lem}[\isn{gcalc\_accbiv.sdq\_acc\_B},
\isn{rga.sdq\_T1\_decW}, \isn{rga.sdq\_c3\_decW}]
\label{lem:dec-decW}
\vp{classical}
\begin{enumerate}
\item Let $R$ be a well-formed term of \rga.  A target calculus with the bivalence rule for $\Acc_R$ derives $(\Acc_R\cdot d)\BB$ from $d\NN$ at every well-formed
  context.
\item \iga extended by the bivalence rule for $\Acc_{\ltv}$ decides
  the Veblen table at well-formed contexts.
\item \iga extended by bivalence of the truth term decides the
  truth-constant table at well-formed contexts.
\end{enumerate}
\end{lem}

\paragraph{Proof.}
(1) The bivalence rule at $X := (\Acc_R\cdot d)\BB$: under the
hypothesis $\Acc_R\cdot d$ the formula $(\Acc_R\cdot d)\BB$ is
derivable, since a derivable formula is decided.  The rule gives
$\neg(\Acc_R\cdot d) \vee (\Acc_R\cdot d)\BB$.  A case split
finishes: in the first case the formula is refuted, and a refuted
formula is decided.  (2) is (1) at $R := {\ltv}$, since the
antecedent of $\kc V$ at $d$ is $\Acc_{\ltv}\cdot d$.  (3) The
antecedent of the first constant of $\Ttr$ at its slot $x$ is the
truth term at $x$, which the bivalence rule of the truth term
decides (\isn{gcalc\_trbiv.ir\_trbiv}).  The antecedent of the
second constant is the hypothesis-truth formula at its two slots
(\isn{rga.HypT}); the extended system decides it
(\isn{itb.sdq\_itb\_HypT\_B}, from the kit of the fold of the \iga
development; not transcribed).
\qed

\medskip
\noindent\textbf{\Cref{thm:eqgiv}} (\isn{rga.sdt\_T1R\_eq\_giv},
\isn{rga.sdt\_c3R\_itb}).
\vp{classical}
\emph{Let $\Gamma$ be a well-formed context and $c$ a well-formed
term of \rga.  (1) $\Gamma \hstr{\Tv} c$ if and only if \iga
extended by the bivalence rule for $\Acc_{\ltv}$ derives
$\Gamma \vdash c$.  (2) If $\Gamma \hstr{\Ttr} c$, then \iga
extended by bivalence of the truth term derives $\Gamma \vdash c$.}

\paragraph{Proof.}
(1) From left to right: the extended system is a target with
\iga's fixed-point rule, and it decides $\Tv$ at well-formed
contexts by \cref{lem:dec-decW}(2); \cref{lem:dec-guard}(3)
applies.  From right to left: \cref{lem:veb-giv} at the restricted
host at $\Tv$, which is a generic host with the constant $\kc V$.
That direction holds at every context and conclusion.  (2)
\Cref{lem:dec-guard}(3) at the system \iga extended by bivalence of
the truth term (\isn{itb.itb\_ent}), with \cref{lem:dec-decW}(3).
\qed

\subsubsection{The saturated case}
\label{app:dec-sat}

Fix a table with \rga antecedents and a bound list $B$.  The host
in this subsection has the \emph{full} fixed-point rule (locale
\isn{sds\_host}).

\paragraph{Saturation and the translation.}
Read a term as a head applied to a list of arguments.  A term is
\emph{saturated} (\isn{sri\_tab.sds\_satA} at the count $0$; the count is
the number of arguments that the term already has) when every
occurrence of a table constant $\kc k$ in it is the head of an
application with at least $\ar(\kc k) + 1$ arguments, and the
arguments are saturated.  More arguments are allowed.  A context is
saturated when its members are (\isn{sri\_tab.sds\_satS\_def}).
The \emph{saturated translation} $\decn$ (\isn{sri\_tab.sds\_N} with an
empty list of pending arguments) reads a term from the head: at a
constant $\kc k$ with the translated arguments
$u_1, \ldots, u_n, b, \vec w$, where $n = \ar(\kc k)$, it yields
\[
  \bigl(\neg\,\ante(\kc k, u_1, \ldots, u_n) \vee b\bigr)\ \vec w ;
\]
at a constant with fewer than $n + 1$ arguments it leaves the
constant in place; and it is a homomorphism at every other term
former.  So $\decn(\ri{\kc k}{\vec t}{b}) =
\neg\,\ante(\kc k, \decn\vec t\,) \vee \decn b$
(\isn{sdt\_tab.sds\_n\_F}): the translation produces the
disjunction itself and not a term that converts to it.

\begin{lem}[the laws of the saturated translation;
\isn{sri\_tab.sds\_n\_wft}, \isn{sri\_tab.sds\_wft\_sat},
\isn{sdt\_tab.sds\_wft\_n}, \isn{sri\_tab.sds\_N\_subf},
\isn{sri\_tab.sds\_satA\_subf}, \isn{sri\_tab.sds\_satA\_subf\_rev},
\isn{sdt\_tab.sds\_hstepx}, \isn{sdt\_tab.sds\_n\_ante},
\isn{sdt\_tab.sds\_pos}, \isn{sdt\_tab.sds\_gfix\_body}]
\label{lem:dec-sat-laws}
\vp{classical}
\begin{enumerate}
\item A well-formed term $t$ of \rga is saturated, and
  $\decn t = t$.  If $t$ is saturated and well-formed in the
  extended language, then $\decn t$ is a well-formed term of \rga.
\item \emph{Substitution.}  If $t$ is saturated and every value of
  the substitution $\sigma$ is saturated, then $\sigma t$ is
  saturated and $\decn(\sigma t) = (\decn \circ \sigma)(\decn t)$.
  If $\sigma t$ is saturated, then $t$ is.  At a renaming of
  variables both hold without a hypothesis.
\item \emph{Head steps.}  If $c$ is saturated and reduces to $c'$
  by one head step of the extended language, then $c'$ is
  saturated and $\decn c$ reduces to $\decn c'$ by one head step of
  \rga.
\item For saturated slots,
  $\decn(\ante(\kc k, \vec t\,)) = \ante(\kc k, \decn\vec t\,)$,
  and the antecedent is saturated.
\item \emph{The grammar.}  If $\Phi$ is saturated and in the
  positive \emph{extended} grammar for a recursion variable, then
  $\decn\Phi$ is in \iga's positive grammar for that variable; the
  same for the negative grammars.  If moreover $\Phi$ is
  well-formed in the extended language, then $\decn\Phi$ is a
  well-formed body of \rga and $\decn(G_\Phi) = G_{\decn\Phi}$.
\end{enumerate}
\end{lem}

\paragraph{Proof.}
(1) to (4) are inductions on terms, on the head step, or on the
definition of $\decn$ with its list of pending arguments; they are
not transcribed.  The law of (2) fails at an unsaturated value.
An illustration, which is not a fact of the development: at a
constant $\kc k$ of arity $1$, the term $x\,a\,b$ with a variable
$x$ is saturated, and the substitution of the unsaturated term
$\kc k$ for $x$ gives $\kc k\,a\,b$, whose translation is
$\neg\,\ante(\kc k, a) \vee b$, while the translation of $x\,a\,b$
with $\kc k$ substituted for $x$ is $\kc k\,a\,b$.

(5) By simultaneous induction on the positive and the negative clauses of the full grammar
(\isn{sdt\_tab.sds\_pos}).  The clauses that the restricted grammar
has are as in \cref{lem:dec-embed}(2), with (1) for the slot
clause.  The remaining clause is the rule-implication: the body is
$\ri{\kc k}{\vec t}{b}$ with slot terms $\vec t$ and $b$ in the
positive grammar.  The slot terms are well-formed terms of \rga in
which the recursion variable is not free.  So $\decn\vec t = \vec
t$, and the recursion variable is not free in
$\ante(\kc k, \vec t\,)$, because a variable that is free in an
antecedent is free in a slot (\isn{sdt\_tab.sdt\_ante\_free}).
Then $\decn(\ri{\kc k}{\vec t}{b}) = \neg\,\ante(\kc k, \vec t\,)
\vee \decn b$.  The antecedent is in the negative grammar by the
clause ``not free'', its negation is in the positive grammar, and
$\decn b$ is in the positive grammar by the induction hypothesis;
the clause for disjunction gives the claim.  The second sentence of
(5) collects (1) and the homomorphism property at the fixed-point
former (\isn{sdt\_tab.sds\_n\_Gfix}).
\qed

\paragraph{The saturated derivations.}
The \emph{saturated step relation} (\isn{sds\_host.sds\_derives\_def})
has the six disjuncts of the step relation of the host with the
full fixed-point rule and the bound list $B$, with two changes.
First, the context and the conclusion of a step are saturated.
Second, the restated substitution row is restricted to a saturated
substituted term (the relation \isn{sri\_tab.sds\_wrows}: the
twelve restated rows, the other eleven unchanged).  \rga's own
substitution row substitutes a well-formed term of \rga, which is
saturated.  Write $\Gamma \decsat c$ for the entailment of this
relation (\isn{sds\_host.sds\_ent}).  Every saturated step is a
step of the host (\isn{sds\_host.sds\_derives\_full}).  The
relation \isn{sds\_host.sds\_derivesR} is the saturated step
relation without the first change.  A proof list is valid for the
saturated relation exactly when it is valid for
\isn{sds\_host.sds\_derivesR} and all its judgments are saturated
(\isn{sds\_host.sds\_valid\_iff}).  These are the ``derivations in
which every occurrence of a table constant is saturated'' of
\cref{thm:saturated}.

\begin{lem}[the saturated induction;
\isn{sds\_host.sds\_into}, \isn{sds\_host.sds\_langW}]
\label{lem:dec-sat-into}
\vp{classical}
\begin{enumerate}
\item Let $\decent$ be a target with \iga's fixed-point rule that
  decides the table.  Then every judgment $\Gamma \vdash c$ of a
  valid proof list of the saturated relation satisfies
  $\decn\Gamma \decent \decn c$.
\item Let $\decent$ be a target with \iga's fixed-point rule that
  decides the table at well-formed contexts.  If such a judgment
  has a well-formed context $\Gamma$ and a well-formed conclusion
  $c$ of \rga, then $\Gamma \decent c$.
\end{enumerate}
\end{lem}

\paragraph{Proof.}
(1) By induction on the proof list.  The induction hypothesis
gives the translations of all earlier judgments, and all earlier
judgments are saturated (\isn{sds\_host.sds\_valid\_sat}).  The
last step is a step of one of the six disjuncts.

\emph{The rows of \rga} (\isn{sds\_host.sds\_row\_rga}) and
\emph{the restated rows} (\isn{sds\_host.sds\_row\_w}).  Each row
is carried to the rule of the same name of $\decent$.  The
substitution row uses \cref{lem:dec-sat-laws}(2) at the saturated
premise and the saturated substituted term; this is where the
restriction of the row is used.  The row for the replacement of
equals writes its premise and its conclusion as substitution
instances of one term $p$; the term $p$ is saturated by the
reverse direction of \cref{lem:dec-sat-laws}(2), and the two sides
of the equation are saturated because the equation is a judgment
of the list.  The four conversion rows use
\cref{lem:dec-sat-laws}(3).  The remaining restated rows commute
with $\decn$ at saturated terms.

\emph{Number induction} (\isn{sds\_host.sds\_row\_nind}) is
carried to number induction of $\decent$ in the same way.

\emph{Rule (I)} (\isn{sds\_host.sds\_row\_I}).  The conclusion
$\ri{\kc k}{\vec t}{b}$ is saturated, so $\vec t$ and $b$ are.
Put $\vec u := \decn\vec t$ and $A := \ante(\kc k, \vec u\,)$.
The translations of the slot premises are
$\decn\Gamma \decent u_i\NN$, and the translation of the premise
under the antecedent is $A, \decn\Gamma \decent \decn b$, by
\cref{lem:dec-sat-laws}(4).  Lines~1 to~5 of the derivation in
\cref{lem:dec-I} give $\decn\Gamma \decent \neg A \vee \decn b$,
which is the translation of the conclusion.  No conversion step
occurs.  The bound premises are not used.

\emph{Rule (E)} (\isn{sds\_host.sds\_row\_E}).  The premise
$\ri{\kc k}{\vec t}{c}$ is a judgment of the list, so it is
saturated, and with it $\vec t$ and $c$.  Lines~2 to~4 of the
derivation in \cref{lem:dec-E} apply to the translations of the
two premises.  No decidedness is used.

\emph{The full fixed-point rule} (\isn{sds\_host.sds\_row\_gfix}).
The step has a body $\Phi$ in the extended positive grammar, a
motive $c_1$, a point $x$, the conclusion $c_1(x)$ and the premises
\[
  \Gamma \vdash G_\Phi \cdot x,
  \qquad
  i\NN,\ \Phi[\lambda c_1](i),\ \Gamma \vdash c_1(i),
  \qquad
  \Gamma \vdash x\NN .
\]
The first premise is saturated, so $\Phi$ and $x$ are.  The
conclusion $c_1(x)$ is saturated, so $c_1$ is, by the reverse
direction of \cref{lem:dec-sat-laws}(2).  By
\cref{lem:dec-sat-laws}(5), $\decn\Phi$ is a well-formed body of
\rga in \iga's grammar, and $\decn(G_\Phi \cdot x) =
G_{\decn\Phi}\cdot\decn x$.  The instance of the body at the motive
is a substitution of saturated terms into a saturated term, so
$\decn(\Phi[\lambda c_1](i)) = (\decn\Phi)[\lambda\,\decn c_1](i)$
(\isn{sdt\_tab.sds\_n\_asub}, \isn{sri\_tab.sds\_n\_bsub}), and
$\decn(c_1(i)) = (\decn c_1)(i)$.  The motive $\decn c_1$ is a
well-formed term of \rga, and the freshness conditions on $i$ pass
to the translations (\isn{sdt\_tab.sds\_nS\_free},
\isn{sdt\_tab.sds\_n\_free}).  So the translations of the three
premises are the premises of \iga's fixed-point rule in $\decent$,
and its conclusion $(\decn c_1)(\decn x)$ is $\decn(c_1(x))$.

(2) Apply (1) to the guarded target of $\decent$, which is a
target with \iga's fixed-point rule that decides the table
(\cref{lem:dec-guard}(1) and~(2)).  The result is
$\decn\Gamma \decG{\decent} \decn c$.  By
\cref{lem:dec-sat-laws}(1), $\decn\Gamma = \Gamma$ and
$\decn c = c$, and since $\Gamma$ is well-formed,
$\Gamma \decent c$.
\qed

\begin{lem}[the converse; \isn{sds\_host.sds\_entR\_gcalc},
\isn{sds\_host.sds\_entR\_gcalc\_gfix},
\isn{sds\_host.sds\_iga\_incl}]
\label{lem:dec-sat-conv}
\vp{classical}
If $\Gamma \igad c$ and $\Gamma$ is saturated, then
$\Gamma \decsat c$.  In particular this holds at every well-formed
context of \rga.
\end{lem}

\paragraph{Proof.}
Consider the relation (\isn{sds\_host.sds\_entR})
\[
  \Gamma \vdash^{\mathrm s\circ} c
  \quad\text{if and only if}\quad
  (\Gamma \text{ saturated implies } \Gamma \decsat c)
  \ \text{ and } c \text{ is a well-formed term of \rga}.
\]
It satisfies the closure conditions of the rules of \rga: a rule
of \rga whose premises are saturated entailments and whose
conclusion has a saturated context and a conclusion that is a
well-formed term of \rga is one more step of the saturated
relation, because the step is a row of \rga and its judgments are
saturated (\isn{sds\_host.sds\_entR\_rule}); the contexts of the
premises of each rule are saturated when the context of the
conclusion is.  It satisfies the closure condition of \iga's
fixed-point rule for the same reason: a body in \iga's grammar is
a body of the full grammar, so the step is a step of the full
fixed-point rule; the context of the step premise is saturated
because the formula $\Phi[\lambda c](i)$ is a well-formed term of
\rga.  The imported embedding theorem
(\isn{gcalc\_gfix.gi\_embed}) gives
$\Gamma \vdash^{\mathrm s\circ} c$ for every judgment
$\Gamma \igad c$, and at a saturated $\Gamma$ this is
$\Gamma \decsat c$.
\qed

\medskip
\noindent\textbf{\Cref{thm:saturated}, part~1}
(\isn{rga.sds\_iga\_eq}; left to right also as
\isn{rga.sds\_sat\_iga}).
\vp{classical}
\emph{Let $T$ be a table with \rga antecedents that \iga decides at
well-formed contexts, and $B$ any bound list.  For every
well-formed context $\Gamma$ and every well-formed term $c$ of
\rga: $\Gamma \decsat c$ if and only if $\Gamma \igad c$.}

\paragraph{Proof.}
From left to right, \cref{lem:dec-sat-into}(2) at \iga's
entailment.  From right to left, \cref{lem:dec-sat-conv}, since a
well-formed context of \rga is saturated.
\qed

\medskip
For part~2 the mechanization relates an arbitrary valid proof list
of the host to the saturated relation.  Call a step an
\emph{unsaturated substitution}
(\isn{sri\_tab.sds\_usub\_def}) when it is a step of the restated
substitution row whose substituted term is not saturated.

\begin{lem}[\isn{sds\_host.sds\_full\_split},
\isn{sds\_host.sds\_full\_list}, \isn{sds\_host.sds\_valid\_of\_R}]
\label{lem:dec-sat-split}
\vp{classical}
\begin{enumerate}
\item Every step of the host is a step of \isn{sds\_host.sds\_derivesR} or an
  unsaturated substitution.
\item Every valid proof list of the host is valid for
  \isn{sds\_host.sds\_derivesR}, or it has a step that is an unsaturated
  substitution and is no step of \isn{sds\_host.sds\_derivesR}.
\item A proof list that is valid for \isn{sds\_host.sds\_derivesR} and all of
  whose judgments are saturated, contexts included, is valid for
  the saturated relation.
\end{enumerate}
\end{lem}

\paragraph{Proof.}
(1) The two relations differ in the restated substitution row
only, and a step of that row substitutes a saturated term or an
unsaturated one (\isn{sri\_tab.sds\_wrows\_split}).  (2) By
induction on the list: if the tail is valid for
\isn{sds\_host.sds\_derivesR}, the head step is a step of that relation, or
by (1) it is an unsaturated substitution that is no such step;
otherwise the tail has such a step.  (3) By induction on the list,
from the definition of the saturated relation.
\qed

\medskip
\noindent\textbf{\Cref{thm:saturated}, part~2}
(\isn{rga.sds\_localize}; at an arbitrary target,
\isn{sds\_host.sds\_localizeW}).
\vp{classical}
\emph{Let $T$ and $B$ be as in part~1.  Let $P$ be a valid proof
list of the host at $T$ and $B$ with the full fixed-point rule that
contains a judgment $\Gamma \vdash c$, with $\Gamma$ a well-formed
context and $c$ a well-formed term of \rga, such that
$\Gamma \nigad c$.  Then (a) some judgment of $P$ has a formula
that is not saturated, in its context or as its conclusion; or (b)
some step of $P$ is an unsaturated substitution and is no step of
\isn{sds\_host.sds\_derivesR}.}

\paragraph{Proof.}
Suppose neither (a) nor (b).  By \cref{lem:dec-sat-split}(2), $P$
is valid for \isn{sds\_host.sds\_derivesR}; by
\cref{lem:dec-sat-split}(3), $P$ is valid for the saturated
relation.  \Cref{lem:dec-sat-into}(2) at \iga's entailment gives
$\Gamma \igad c$.
\qed

\medskip
The body states the alternative as ``the list contains a table
constant with fewer than its full number of arguments, in a
formula of some judgment or as the term substituted by a step of
the substitution rule''.  Alternative (a) is the first case and
alternative (b) is the second; (b) adds that the step is no step
of \isn{sds\_host.sds\_derivesR}, that is, the same step does not arise from
another row or from a saturated substituted term.

\paragraph{The examples of \S\ref{sec:rfix}.}
The predecessor table has \rga antecedents
(\isn{rga.sds\_pred\_tab}), and \iga decides it at every context:
at slots $x$, $y$ with $x\NN$ and $y\NN$, \iga derives
$(S\,y = x)\BB$ by the rule that an equation between numbers is
decided (\isn{rga.sds\_pred\_decided\_iga}, by \isn{gi.sds\_pred\_bool}, that is, by the rules \isn{gcalc.ir\_eqTI} and \isn{gcalc.ir\_suc\_TI} of \iga's calculus).  So \cref{thm:decided} and both parts of
\cref{thm:saturated} hold there (\isn{rga.sds\_pred\_iga\_eqRW},
\isn{rga.sds\_pred\_iga\_eq}, \isn{rga.sds\_pred\_localize}).  The
table with one constant of arity $1$ and the antecedent $t = 0$
is treated in the same way (\isn{rga.sdt\_tab\_tiny},
\isn{rga.sdt\_tiny\_decided\_iga}, \isn{rga.sds\_tiny\_iga\_eq}).
The saturated derivation of $\neg(0 = S\,0)$ that applies the full
fixed-point rule at the body of $\Wri{\kc{pd}}$ is the fact
\isn{sds\_pex.sds\_pex\_ctl}: a valid proof list of the saturated
relation at the empty bound list whose last step is a step of the
full fixed-point rule at that body.  The body is in the extended
grammar and not in the restricted one (\isn{rga.sds\_pred\_body}).
The appendix does not transcribe this derivation.

\subsubsection{What is not shown}

\begin{itemize}
\item Whether the host with the full fixed-point rule, at a table
  with \rga antecedents that \iga decides at well-formed contexts,
  derives a judgment of \rga's language at a well-formed context
  that \iga does not derive.  The question is open in the
  development (the open question of \S\ref{sec:rfix}).  Part~2 of
  \cref{thm:saturated} says where a derivation of such a judgment
  would differ from a saturated one, and no theorem says that such
  a derivation exists or that none does.
\item A converse of \cref{thm:eqgiv}(2): no theorem says that
  every judgment of \iga extended by bivalence of the truth term is
  a judgment of the restricted host at $\Ttr$.
\item Statements about a closed instance of an antecedent.
  ``\iga does not decide the table'' is the negation of a statement
  that is uniform in contexts and slots; no theorem here says that
  \iga leaves a particular closed instance of an antecedent
  undecided.
\item \Cref{thm:eqgiv} and part~1 of \cref{cor:notdecided} at a
  bound list other than the empty one.  \Cref{thm:decided} and
  \cref{thm:saturated} hold at every bound list.
\item The proofs of the syntactic laws
  (\cref{lem:dec-tr,lem:dec-sat-laws}(1) to~(4)), the case-by-case
  checks that the pullback, the guarded target and the relation of
  \cref{lem:dec-sat-conv} satisfy the closure conditions of the
  rules of \rga, and the row-by-row cases of the inductions for the
  rows of \rga, are summarized and not transcribed.
\item The imported facts: the embedding theorem
  \isn{gcalc\_gfix.gi\_embed}; the second incompleteness theorem
  for \iga (\isn{rga.gi\_goedel2\_ConIGA}); the non-closure of \iga
  under the bivalence rule (\isn{gi.gi\_not\_AccBiv}); the facts of
  the \iga development behind \cref{lem:dec-decW}(3); and the
  derivation of $\ConIGA$ at the truth-constant table, which is the
  subject of \S\ref{app:tr-conIGA}.
\end{itemize}

\providecommand{\cmpxnr}[1]{\mathrm{nr}(#1)}            %
\providecommand{\cmpxtr}[1]{\mathrm{tr}(#1)}            %
\providecommand{\cmpxr}{\Vdash}                         %
\providecommand{\cmpxlt}{\mathit{lt}}
\providecommand{\cmpxod}{\mathit{od}}
\providecommand{\idprv}{\mathrm{Prv}^{\circ}_1}        %
\providecommand{\idvp}[1]{\mathrm{Prv}_{#1}}            %
\providecommand{\idup}{\mathrm{Prv}_{<\omega}}          %
\providecommand{\idwp}{\mathrm{Prv}_{\omega}}          %
\providecommand{\cmpdv}[3]{\vdash^{#2}_{#1;\,#3}}       %
\providecommand{\cmpd}[2]{\vdash^{#1}_{#2}}             %
\providecommand{\cmpdz}[2]{\vdash^{\circ\,#1}_{#2}}     %

\subsection{The mechanized facts of the comparison section}
\label{app:cmp-top}

This section treats the facts of \S\ref{sec:compare}
that are theorems of the development: \cref{prop:calib}, the
derivations of the termination sentences, the bound theorems that
tie these sentences to Theorem~4.0
of~\cite{buchholz87independence}, the mechanization of that theorem's
proof at every finite level and at $\omega$ for derivability
predicates of the development, with the earlier mechanization at level~$1$,
the classical readings in HOL, the
bridge theorems, and the interpretation of the accessibility
calculus (\cref{thm:interp}, \cref{cor:interp}).
This section is a \emph{proof sketch} in the sense of the head of this
appendix: it restates each result with its hypotheses and its
Isabelle name, names the key lemma, and gives the structure of the
mechanized proof with each step tied to a named fact; it transcribes
no case of an induction, except the step premise of the induction of
\S\ref{app:cmp-calib}, a derivation of \rga given case by case.  The checked proof of each result is the
Isabelle fact named at the result.  The names of this section that
begin with \isn{vpc\_}, \isn{otw\_}, \isn{otq\_}, \isn{ot\_rd\_}
and \isn{b87}, and the name \isn{ot\_wf\_cnt},
when they carry no qualifier, are declared at the top level.  The statements of
\S\ref{sec:compare} that are labeled \lab{cited}, \lab{argued} or
\lab{predicted} are not theorems of the development, and this
section adds nothing to them (\S\ref{app:cmp-full} gives those that
the main text only names): no ordinal is formalized, no
non-derivability in a classical theory is a theorem of the
development, and every statement about an order type or about a
classical theory stays exactly as \S\ref{sec:compare} and
\S\ref{app:cmp-full} have it.  As in
that section, the label \lab{hol} marks a theorem of HOL, where the
other sections of the appendix write \textsc{[classical]}.

\subsubsection{No infinite descent: part~1 of the proposition}
\label{app:cmp-calib}

Fix a table $T$ and a bound list $B$, and write $\vdash$ for
$\hstb{T}{B}$.  The \emph{restricted entailment} of the host
(\isn{sri\_host.sgv\_entR}) is
\[
  \Gamma \cmpxr c \quad\text{iff}\quad \Gamma \vdash c
  \text{ and $c$ is well-formed in the language of \rga.}
\]
The conclusion is asked to be a term of \rga; the context may contain
rule-implications.  The restricted entailment is closed under the
rules of \iga, the fixed-point rule at bodies of \iga's grammar
included (\isn{sgf\_hostG.sgv\_gcalc\_gfix}), so every derived rule that
the \iga development proves for an arbitrary calculus with these
rules holds of $\cmpxr$.  Two tools carry the proof.

\begin{lem}[Induction along \iga's accessibility atom in the host;
\isn{sgf\_hostG.sgv\_TI\_R}]
\label{app:cmp-lem-ti}
\lab{hol; an admissible rule of the host}
Let $R$ be a closed well-formed term of \rga, $c$ a motive that is
well-formed in the language of \rga, and $\Gamma$ a context that is
well-formed in the extended language.  Suppose
$\Gamma \cmpxr \Acc_R \cdot x$ and $\Gamma \cmpxr x\NN$, and suppose
that for every context $\Delta$ that is well-formed in the extended
language and derives everything $\Gamma$ derives, and every term $z$,
\[
  \Delta \cmpxr z\NN \ \text{ and }\
  \Delta \cmpxr \forall y.\ \neg R(y, z) \vee c(y)
  \quad\text{give}\quad \Delta \cmpxr c(z).
\]
Then $\Gamma \cmpxr c(x)$.
\end{lem}

\noindent
The lemma is the fixed-point rule of the host at \iga's
accessibility body, in a form whose step premise may be used in any
extension of the context.  The lemma is the counterpart, for \iga's
atom, of rule~1 of \cref{prop:kit}; the proof of \cref{thm:veblen}
uses the same lemma at $R = \ltv$ (\cref{lem:veb-ti}).

\begin{lem}[Carrying a derived rule of \rga into the host;
\isn{sgf\_host.sgc\_via}]
\label{app:cmp-lem-via}
\lab{hol}
Let $a_1, \ldots, a_m$ and $c$ be terms such that, for every
well-formed context $\Theta$ of \rga, $\Theta \rgad a_i$ for all $i$
implies $\Theta \rgad c$.  If $\Gamma \cmpxr a_i$ for all $i$, then
$\Gamma \cmpxr c$.
\end{lem}

\noindent
The proof applies the rule of \rga at the context $a_1, \ldots, a_m$,
which is well-formed in \rga's language because each $a_i$ is, embeds
the resulting derivation of \rga into the host, and cuts the $a_i$.
This step is how a derivation of \rga is used in a context of the
host that is not a context of \rga.

\medskip
\noindent\textbf{\Cref{prop:calib}, part~1}
(\isn{sgf\_host.sgc\_GTI\_of\_WF}).
\lab{hol; an admissible rule of the host at every table and bound
list}
\emph{Let $F$, $\cmpxod$, $\cmpxlt$ and $R$ be closed well-formed
terms of \rga such that \rga derives from no hypothesis the three
sentences
$\forall p.\,\forall n.\ (F \cdot p \cdot n)\NN$,
$\forall x.\ (\cmpxod \cdot x)\NN$ and
$\forall y.\,\forall x.\ \neg\,\cmpxlt(y,x) \vee R \cdot y \cdot x$.
Let $\Gamma$ be well-formed in the extended language.  If
$\Gamma \vdash \WF(R)$, then}
\[
  \Gamma \vdash \forall p.\ \neg\,\forall n.\
      \cmpxlt\bigl(\cmpxod(F \cdot p \cdot S\,n),\,
                   \cmpxod(F \cdot p \cdot n)\bigr) .
\]
The statement is the main text's.  Its hypotheses are three
derivations in \rga, and its content is a passage from one
derivability fact of the host to another.

\pfsketch
The mechanization proves the statement for the restricted entailment
first (\isn{sgf\_host.sgc\_GTI\_of\_WF\_R}); the statement above
follows because $\WF(R)$ and the conclusion are terms of \rga.  Write
$\mathrm{ND}(p)$ for $\neg\,\forall n.\ \cmpxlt(\cmpxod(F \cdot p
\cdot S\,n), \cmpxod(F \cdot p \cdot n))$, ``the sequence of $p$ does
not descend forever'' (\isn{rga.gzND}).  The motive, taken from the
\iga development (\isn{rga.gzM}), is
\[
  M(z) \;\equiv\; \forall p.\,\forall n.\
     \neg\bigl(\cmpxod(F \cdot p \cdot n) = z\bigr) \vee \mathrm{ND}(p) ,
\]
``no sequence that passes through $z$ descends forever''.  Let
$\Delta$ extend $\Gamma$ and let $\Delta \cmpxr p\NN$.
\begin{enumerate}
\item The two totality sentences give
  $\Delta \cmpxr y_0\NN$ for $y_0 = \cmpxod(F \cdot p \cdot 0)$.
  The sentence $\WF(R)$, instantiated at $y_0$, is
  $\neg D(y_0) \vee \Acc_R(y_0)$ with $D$ the domain of all numbers;
  $D(y_0)$ follows from $y_0\NN$, and a disjunctive syllogism gives
  $\Delta \cmpxr \Acc_R(y_0)$.
\item \Cref{app:cmp-lem-ti} at the motive $M$ and the point $y_0$
  gives $\Delta \cmpxr M(y_0)$, once its step premise is supplied.
\item The step premise is: from $z\NN$ and
  $\forall y.\ \neg R(y,z) \vee M(y)$, derive $M(z)$.  This is a
  derived rule of \rga under the three sentences of the hypothesis
  (\isn{rga.gz\_prog\_stepR}), and \cref{app:cmp-lem-via} carries the
  rule into the host.  The derivation in \rga fixes numbers $p$ and
  $n$, writes $s$ for $\cmpxod(F \cdot p \cdot n)$ and $y$ for
  $\cmpxod(F \cdot p \cdot S\,n)$, and splits on the equation
  $s = z$, which is decided at numbers.  If $\neg(s = z)$, the first
  disjunct of the instance of $M(z)$ holds.  If $s = z$, the
  induction hypothesis at $y$ is the disjunction
  $\neg R(y, z) \vee M(y)$.  In the case $M(y)$, the instance of
  $M(y)$ at $p$ and $S\,n$ and the reflexivity of equality give
  $\mathrm{ND}(p)$.  In the case $\neg R(y, z)$, the third sentence
  of the hypothesis at $y$ and $s$ is the disjunction
  $\neg\,\cmpxlt(y, s) \vee R(y, s)$: its first disjunct says that
  the sequence of $p$ does not descend at the index $n$, which gives
  $\mathrm{ND}(p)$, and its second disjunct, transported along
  $s = z$, contradicts $\neg R(y, z)$.  Every case distinction of the
  derivation is the elimination of a disjunction that a hypothesis
  supplies, or the decided equation $s = z$; no bivalence of $R$ or
  of $\cmpxlt$ is used.
\item A second derived rule of \rga (\isn{rga.gz\_M\_ND}), carried
  over in the same way, passes from $M(y_0)$ to $\mathrm{ND}(p)$: the
  sequence of $p$ passes through $y_0$ at the index $0$.  Universal
  introduction over $p$ closes the proof.
\end{enumerate}

\paragraph{The difference from the proof in the \iga development.}
Part~1 is a port of a lemma of the \iga development
(\isn{gi.gi\_GTI\_of\_bound}), whose steps~2 to~4 are the same.  The
lemma of the \iga development has, in place of the hypothesis
$\Gamma \vdash \WF(R)$, a derived bound: \iga derives that every
value of $\cmpxod$ lies, in the Veblen order, below the code of a
notation $\alpha < \varphi(\omega, 0)$, and the comparison $\cmpxlt$
lies inside the Veblen order.  Step~1 of that proof obtains
accessibility from the bound.  Here step~1 reads accessibility off
the derived sentence $\WF(R)$, and the order term $R$ is arbitrary;
the progressiveness rule of step~3 is the \iga development's rule
with $R$ in the place of the Veblen order term, and the two rules
coincide at that term (\isn{rga.gzCmpR\_vOp}).  The proofs of
\isn{rga.gz\_M\_ND} and of the facts that the progressiveness rule
uses are imported from the \iga development and are not transcribed.

\subsubsection{Consistency from a reduction: part~2 of the proposition}
\label{app:cmp-con}

\noindent\textbf{\Cref{prop:calib}, part~2}
(\isn{sgf\_host.sgc\_ConOf\_of\_gentzen}).
\lab{hol; an admissible rule of the host at every table and bound
list}
\emph{Under the hypotheses of the main text on the schemas
$\mathit{Chk}$, $\mathit{Fr}$, $\mathit{Af}$ and the terms
$\mathit{bad}$, $r$, $\cmpxod$, $\cmpxlt$, $F$ and $R$:
$\emptyset \vdash \WF(R)$ implies
$\emptyset \vdash \forall p.\ \neg\,\mathit{Chk}(p, \mathit{bad})$.}

\smallskip
The mechanized statement groups the hypotheses into three predicates
of the \iga development and three separate hypotheses, as follows.
\begin{itemize}
\item \emph{The checker kit} (\isn{rga.gzKit}): $\mathit{Chk}$,
  $\mathit{Fr}$ and $\mathit{Af}$ commute with substitution;
  $\mathit{Chk}(p,c)$ and $\mathit{Fr}(p)$ are well-formed when $p$
  and $c$ are; in every well-formed context $\Gamma$ of \rga,
  $\Gamma \rgad p\NN$ and $\Gamma \rgad c\NN$ give
  $\Gamma \rgad \mathit{Chk}(p,c)\BB$, and $\Gamma \rgad p\NN$ gives
  $\Gamma \rgad \mathit{Fr}(p)\BB$; $\mathit{bad}$ is closed, and
  $\emptyset \rgad \mathit{bad}\NN$ and
  $\emptyset \rgad \mathit{Af}(\mathit{bad})$.
\item \emph{The reduction} (\isn{rga.GRedA}): $r$, $\cmpxod$ and
  $\cmpxlt$ are closed and well-formed, and \rga derives from no
  hypothesis that $r$ is total and the reduction sentence of the main
  text.
\item \emph{The iteration} (\isn{rga.gzIterA}): $F$ is closed and
  well-formed, and \rga derives from no hypothesis that $F$ is total
  and the two iteration sentences of the main text.
\item Separately: \rga derives from no hypothesis the safety of the
  fragment (\isn{rga.gzSafeF}), the totality of $\cmpxod$, and that
  $\cmpxlt$ lies inside $R$; and $R$ is closed and well-formed.
\end{itemize}
The list is the list of the main text.  Part~2 is stated at the empty
context only.

\pfsketch
Two steps.  First, part~1 at the empty context gives
$\emptyset \vdash \forall p.\ \mathrm{ND}(p)$.  Second, the \iga
development has a derivation in \rga of the consistency sentence from
that sentence as a hypothesis:
\[
  \forall p.\ \mathrm{ND}(p) \;\rgad\;
  \forall p.\ \neg\,\mathit{Chk}(p, \mathit{bad})
\]
under the kit, the safety of the fragment, the reduction and the
iteration (\isn{rga.gzA\_con\_of\_GTI\_hyp}).  The proof of this fact
is imported and is not transcribed; the main text says, after the
proposition, what kind of conditional the fact is.  The derivation is
embedded into the host and cut against the result of the first step.

\paragraph{The instance, and the difference from the \iga
development.}
The development instantiates part~2 once, at \rga's own checker with
its fragment, its scan and the code of $0 = 1$
(\isn{sgf\_host.sgc\_ConRGA\_of\_gentzen}): the kit holds there, and
the safety of the fragment is a theorem of \rga.  The conclusion is
that the host derives \rga's consistency sentence, and the theorem
keeps the reduction and the iteration as hypotheses; no theorem of
the development supplies a reduction.  The corresponding theorem of
the \iga development (\isn{gi.gi\_ConOf\_of\_gentzen\_gen}) differs
from part~2 as its part~1 differs: it has the bound below
$\varphi(\omega,0)$ where part~2 has $\emptyset \vdash \WF(R)$.

\subsubsection{The termination sentences}
\label{app:cmp-term}

The termination sentences of \S\ref{sec:compare} are derived by
part~1 of \cref{prop:calib} followed by a step inside \rga.  For a
level $k$ the development defines closed terms of \rga: a sequence
term $F_k$, the development's coding of the sequences
$c^n_k[1][2]\cdots[j]$ of~\cite[p.~204]{buchholz86new}, whose
starting term $c^n_k$ has $n$ symbols $D_k$, with the arguments $n$
for the sequence and $j$ for the position; an assignment $\cmpxod$ that computes the identity; and
a comparison $\cmpxlt_k$ (\isn{rga.sgcF}, \isn{rga.sgcOd},
\isn{rga.sgcLt}).
\rga derives that $F_k$ is total, that the assignment is total, and
that $\cmpxlt_k$ lies inside $\ltk k$ (\isn{rga.sgc\_itT},
\isn{rga.sgc\_odT}, \isn{rga.sgc\_cmpR\_lt}).  The starting term
$D_0 D^n_k 0$ of~\cite{buchholz87independence} has $n+1$ symbols
$D_k$, so the sequence of $F_k$ at $n+1$ is the sequence of the
Corollary to Theorem~4.0 there at $n$ (\lab{hol},
\isn{rga.b87c\_matrix}; \S\ref{app:cmp-bound}).  All facts in the table
are admissible rules of the host or, in the last column, derivations
in the named host.
\begin{center}
\small
\begin{tabular}{@{}>{\raggedright\arraybackslash}p{0.2\linewidth}>{\raggedright\arraybackslash}p{0.4\linewidth}>{\raggedright\arraybackslash}p{0.32\linewidth}@{}}
\toprule
sentence & the rule, at every table and bound list
  & \lab{derived} at a host, from no hypothesis\\
\midrule
at a fixed level $k$:
$\forall n.\,\exists j.\ F_k \cdot n \cdot j = 0$
(\isn{rga.sgcLit})
  & from $\emptyset \vdash \WF(\ltk k)$
    (\isn{sgf\_host.sgc\_B87\_lit\_T}; the no-descent form is
    \isn{sgf\_host.sgc\_B87\_T})
  & at $\Tu$, for every $k \ge 1$
    (\isn{rga.sgc\_B87\_lit\_univ}); at every table for $\ltk k$
    (\isn{sgo\_ex.sgc\_B87\_lit\_otk}); at $\Tbh$, for $k = 1$
    (\isn{rga.sgb\_T\_B87\_lit1}, \cref{prop:bh1})\\
uniform: $\forall k.\,\forall n.\,\exists j.\
F_{\mathrm U} \cdot \langle k,n\rangle \cdot j = 0$ (\isn{rga.sgcUni})
  & from $\emptyset \vdash \WF(\ltw)$
    (\isn{sgf\_host.sgc\_B87\_uni\_T})
  & at $\Tl$ (\isn{rga.sgc\_B87\_uni}); at $\Tc$
    (\isn{rga.scl\_B87\_uni}); at one further table, which the main
    text does not describe (\isn{rga.sgc\_B87\_uni\_union})\\
at $\omega$, coded (\isn{rga.sgcWLit})
  & from $\emptyset \vdash \forall x.\,\Acc_{\ltq}(x)$
    (\isn{sgf\_host.sgcw\_lit\_of\_accT})
  & at $\Tq$ (\isn{rga.sgcw\_B87W})\\
\bottomrule
\end{tabular}
\end{center}
In each row the rule is proved in two steps: part~1 of
\cref{prop:calib}, at the order of the row and at the terms of the
row, gives the no-descent sentence; and a derived rule of \rga
(\isn{rga.sgc\_lit\_of\_T} in the first row), carried into the host by
\cref{app:cmp-lem-via}, passes from the no-descent sentence to the
sentence of the table, which says that every sequence reaches $0$.
The last column applies the rule to the well-foundedness sentence of
\cref{thm:four}, part~2, part~3 and part~4.  In the third row a
first step passes from the accessibility sentence to $\WF(\ltq)$ by
the rule \isn{rga.sgcw\_WF\_of\_acc} of \S\ref{app:four-neg}.

Three remarks on what the rows say.  In the first row, ``for every
$k \ge 1$'' is quantification in HOL over one sentence per $k$,
while the uniform sentence of the second row is one sentence of the
host.  The rule of the third row is the content of the sentence of
\S\ref{sec:compare} that every host derives the coded sentence from
accessibility of every number along $\ltq$: the rule passes from
derivability of the accessibility sentence from no hypothesis to
derivability of the coded sentence from no hypothesis, at every
table and bound list, and the development states no derived
implication between the two sentences.  And the terms $F_k$ and
their companions are ports, clause by clause, of the definitions of
the source.  Theorems of HOL relate the numbers that these terms
compute to a port of the function $H$ of the source and to the
conclusion of its Theorem~4.0 (\isn{rga.b87c\_bound},
\isn{rga.b87c\_boundW}, \isn{rga.b87c\_bound\_uni} and the descent
forms; \S\ref{app:cmp-bound}).  That the ports are the clauses that
the source prints is not a theorem; \S\ref{sec:compare} says so
under the label \lab{argued}.

\subsubsection{The bound theorems for Theorem~4.0 of Buchholz 1987}
\label{app:cmp-bound}

This subsection states the theorems of HOL behind
\S\ref{sec:cmp-term} on the termination sentences and behind
\S\ref{sec:cmp-wfk} and \S\ref{sec:cmp-wfw} on $\WF(\ltk k)$ and $\WF(\ltw)$.  All statements here
are labeled \lab{hol}.  They are statements about two HOL datatypes
of terms and about the values of primitive recursive functions; no
statement mentions a host, a derivation or a classical theory.  The
quotations of the source are in \S\ref{sec:compare}.

\paragraph{The setting.}
The \emph{OT terms} are the terms with finite levels of
\S\ref{app:four-neg}; the \emph{ported system} is the HOL port of
Buchholz's terms with the label $\omega$ of \S\ref{app:cmp-bridge},
and $e$ is the embedding of the first into the second
(\isn{otw\_emb}).  Both carry a port, clause by clause, of the
source's operation $a[z]$ (\isn{b87\_fs} on the OT terms,
\isn{b87w\_fs} on the ported system), and of the identification of a
number $n$ with the sum of $n$ terms $D_0 0$.  On the OT terms the
statements below are about the valid countable terms; on the ported
system they are about the valid terms all of whose top-level
summands have level $0$.  A step $a \mapsto a[n]$ at a number $n$
from a nonzero term of one of these two sets stays inside the set,
and the sets contain the terms
that the sequences of the termination sentences visit.  In this
subsection $a[n]$, $c^n_v$ and $H$ denote the ports.

\paragraph{The function $H$ and Lemma~3.6(a).}
The port of $H$ has the two equations of the source as its two
defining equations,
\[
  H_0(n) = n, \qquad H_a(n) = H_{a[n]}(n+1) \ \text{ for } a \neq 0
\]
(\isn{b87c\_H} on the OT terms, \isn{b87cw\_H} on the ported
system).  The recursion terminates on the two sets of terms named
above.  On the OT terms, a step $a \mapsto a[n]$ from a nonzero
valid countable term leads to a smaller valid countable term
(\isn{b87c\_step}), and the comparison of the OT terms is
well-founded on the valid countable terms (\isn{ot\_wf\_cnt}).  On
the ported system the corresponding argument goes through the
well-foundedness of the order of the own-terms system on its terms
with levels (\isn{otq\_wf\_cnt}), into which the ported terms
embed.  The source defines $H_a$ for all terms $a$ of
its set $T_0$; the second equation of the port is proved, and used,
on the two sets only (\isn{b87c\_H\_unf}).

\medskip
\noindent\textbf{Lemma~3.6(a) of the source, for the port}
(\isn{b87c\_lem36a}, \isn{b87cw\_lem36a}).
\lab{hol}
\emph{For a nonzero term $a$ of the set and every number $n$,}
\[
  H_a(n) \;=\; \min\{\,k > n : a[n][n+1]\cdots[k-1] = 0\,\} .
\]

\pfsketch
The proof is the source's: $H_a(n) = H_{a[n]}(n+1) = \cdots =
H_0(m) = m$ for the least such $m$.  The mechanization proves three
facts by one induction along the well-founded descent
$a \mapsto a[n]$ (\isn{b87c\_H\_core}): $n \le H_a(n)$; the iterate
$a[n][n+1]\cdots$ after $H_a(n) - n$ steps is $0$; and no iterate
after fewer steps is $0$.  Each fact at $a \neq 0$ follows from the
same fact at $a[n]$ and $n+1$ by one unfolding of $H$.  The lemma
restates the three facts: $H_a(n)$ is the least $k > n$ at which the
iterate is $0$.

\smallskip
Two values of the port are proved as tests of the transcription:
$H_i(n) = i + n$ at a number $i$ (\isn{b87c\_H\_num}), and
$H_{D_0 1}(n) = 2n + 2$ (\isn{b87c\_test\_D01}), both printed in the
source~\cite[p.~143]{buchholz87independence}.

\paragraph{The starting terms.}
The source of Theorem~4.0 sets $c^n_v := D_0 D^n_v 0$ with
$D^0_v a := D_v a$, so its $c^n_v$ has $n+1$ symbols
$D_v$~\cite[p.~142]{buchholz87independence}.  The development's
sequences start from the terms \isn{otw\_cnk}, which
follow~\cite[p.~204]{buchholz86new}: the term at $k$ and $n$ has $n$
symbols $D_k$.  The port of the first convention (\isn{b87c\_c}) is
the second at $n+1$:
\[
  c^n_k \;=\; \text{the starting term of the development at $k$ and $n+1$}
\]
(\isn{b87c\_c\_cnk}); and likewise at the label $\omega$ on the
ported system (\isn{b87cw\_c\_seq}).  The terms $c^n_k$ and
$c^n_\omega$ belong to the sets on which the equations of $H$ are
proved.

\paragraph{The matrices and the bounds.}
Let $f_k$, $f_\omega$ and $f_{\mathrm U}$ be the primitive recursive
functions of \S\ref{sec:compare}: $f_k(n,j)$ is the number that the
definition behind the term $F_k \cdot n \cdot j$ computes,
$f_{\mathrm U}(k,n,j)$ the number behind
$F_{\mathrm U} \cdot \langle k,n\rangle \cdot j$, and
$f_\omega(n,j)$ the second component of the pair behind
$F_\omega \cdot n \cdot j$.

\medskip
\noindent\textbf{The matrices} (\isn{rga.b87c\_matrix},
\isn{rga.b87cw\_matrix}).
\lab{hol}
\emph{For all $k$, $n$ and $j$: $f_k(n+1, j) = 0$ exactly when
$c^n_k[1][2]\cdots[j] = 0$; and $f_\omega(n+1, j) = 0$ exactly when
$c^n_\omega[1][2]\cdots[j] = 0$.}

\medskip
\noindent\textbf{The bounds} (\isn{rga.b87c\_bound},
\isn{rga.b87c\_boundW}, \isn{rga.b87c\_bound\_uni}).
\lab{hol}
\emph{For all $k$, $n$ and $m$: $f_k(n+1, m) = 0$ implies
$H_{c^n_k}(1) \le m + 1$; $f_\omega(n+1, m) = 0$ implies
$H_{c^n_\omega}(1) \le m + 1$; and $f_{\mathrm U}(k, n+1, m) = 0$
implies $H_{c^n_k}(1) \le m + 1$.}

\medskip
\noindent\textbf{The conclusion of Theorem~4.0 fails}
(\isn{rga.b87c\_not\_thm40}, \isn{rga.b87c\_not\_thm40W},
\isn{rga.b87c\_not\_thm40\_uni}).
\lab{hol}
\emph{For every $k$ there is no number $p$ such that for every
$n \ge p$ some $j < H_{c^n_k}(1)$ has an $m$ with $m + 1 = j$ and
$f_k(n+1, m) = 0$.  The same holds with $f_\omega(n+1, m)$ and
$H_{c^n_\omega}(1)$, and, for every $k$, with
$f_{\mathrm U}(k, n+1, m)$ and $H_{c^n_k}(1)$.}

\pfsketch
The matrices compose facts that the development proves for the
derivations of the termination sentences and for their readings: the
number $f_k(n,j)$ is the code of the $j$-th member of the ported
sequence from the development's starting term
(\isn{rga.pr2fi\_oSeq}; at $\omega$, \isn{rga.sgcw\_reading}), the
code is $0$ exactly for the term $0$, and the starting term at $n+1$
is $c^n_k$.  For a bound, let $f_k(n+1, m) = 0$.  By the matrix the
iterate $c^n_k[1][2]\cdots[m]$ is $0$.  By the third fact of the
proof of Lemma~3.6(a), no iterate from the index $1$ after fewer
than $H_{c^n_k}(1) - 1$ steps is $0$; so $m \ge H_{c^n_k}(1) - 1$.
The uniform function has the values of the functions at the levels,
$f_{\mathrm U}(k,n,j) = f_k(n,j)$ (\isn{rga.pr2fi\_oSeqU\_eq}).  The
third statement is immediate from the bound: a $j < H_{c^n_k}(1)$
with $j = m + 1$ and $f_k(n+1, m) = 0$ would contradict the bound, at
every $n$ (\isn{rga.b87c\_no\_witness}).  The offsets are those of the
proof of the Corollary in the source, which passes from the sentence
with $[1]\cdots[k]$ to the sentence with $[1]\cdots[k-1]$ before it
applies Theorem~4.0~\cite[p.~143]{buchholz87independence}.

\paragraph{The descent forms.}
Let $t_k$ and $t_{\mathrm U}$ be the primitive recursive tests of
the orders $\ltk k$ and $\ltw$ of \S\ref{sec:compare}.  The test
$t_k(y,x)$ is $0$ exactly when the pair $(y,x)$ lies in
$\cmpxtr{\ltk k}$ (\isn{rga.pr2fi\_sgcLtIdx}), and
$t_{\mathrm U}(y,x)$ is $0$ exactly when $(y,x)$ lies in
$\cmpxtr{\ltw}$ (\isn{rga.pr2fi\_sgcLtUIdx}); $\cmpxtr{R}$ is the
true relation of a comparison term $R$ in the least omega-model
(\S\ref{app:cmp-read}).  At $\omega$ the test is the primitive
recursive test of the order $\ltq$, which is $0$ at $(y,x)$ exactly
when the pair lies in the reading of the comparison of the own-terms
package (\isn{idw\_Rq}, \isn{idw\_Rq\_sgq}); the pair that the
definition behind $F_\omega \cdot n \cdot j$ computes is the
\emph{state} $s(n,j)$, and $s_q(n,j)$ is its \emph{measured value},
the number that the assignment of the host's no-descent sentence at
$\omega$ gives to the state (\isn{idw\_Sq}, \isn{idw\_Sq\_val}).

\medskip
\noindent\textbf{Failure of descent} (\isn{rga.b87c\_nodesc\_iff},
\isn{rga.b87c\_bound\_desc}; \isn{rga.b87c\_nodescU\_iff},
\isn{rga.b87c\_bound\_descU}; \isn{rga.b87cw\_nodesc\_iff},
\isn{rga.b87cw\_bound\_desc}).
\lab{hol}
\emph{For all $k$, $n$ and $j$:
$t_k(f_k(n,j+1), f_k(n,j)) \neq 0$ exactly when $f_k(n,j) = 0$.
Hence $t_k(f_k(n+1,m+1), f_k(n+1,m)) \neq 0$ implies
$H_{c^n_k}(1) \le m + 1$.  The same two statements hold of
$t_{\mathrm U}$ and the sequences $j \mapsto f_{\mathrm U}(k,n,j)$.
At $\omega$, for all $n$ and $j$: the test of $\ltq$ fails between
the measured values $s_q(n,j+1)$ and $s_q(n,j)$ exactly when the
second component of the state $s(n,j)$ is $0$, that is, when
$f_\omega(n,j) = 0$.  Hence a failure of the test between
$s_q(n+1,m+1)$ and $s_q(n+1,m)$ implies
$H_{c^n_\omega}(1) \le m + 1$.}

\pfsketch
The test is read on its own definition, with no fact about the
omega-model: $t_k(y,x) = 0$ exactly when $y$ and $x$ decode to valid
countable terms with levels at most $k$, the first below the second
(\isn{rga.b87c\_lt\_read}).  Every member of a sequence is such a
term, and a nonzero member lies above its successor
(\isn{b87\_two}); so the test is $0$ at a nonzero member.  At a
member that is $0$ the test is nonzero, since no term lies below the
term $0$.  The second statement is the
first followed by the bound.  The development also states the first
statement with membership in $\cmpxtr{\ltk k}$ in the place of the
test (\isn{rga.b87c\_nodesc\_iff\_rel}).

At $\omega$ the test of $\ltq$ is read in the same way, on its own
definition, through a fixed embedding of the ported system into the
own terms (\isn{b87w\_embw}), which keeps the order
(\isn{b87w\_embw\_lt}).  The first component of a state is a level
above the finite levels of its member, and the second component is
the code of the member with the label $\omega$ renamed to that
level; the measure takes the renaming back
(\isn{b87w\_embq\_rho}), so the measured value $s_q(n,j)$ is the code
of the image under the embedding of the $j$-th member of the ported
sequence (\isn{rga.sgcw\_od\_read}, with the code form
\isn{rga.pr2fi\_oEmbQ\_code} of the reading of the measure), and
this code passes the validity test of the own terms
(\isn{rga.sgcw\_od\_pjp}).  Hence, for all $n$, $i$ and $j$, the
test of $\ltq$ between $s_q(n,i)$ and $s_q(n,j)$ is $0$ exactly when
the $i$-th member lies below the $j$-th in the order of the ported
system (\isn{rga.b87cw\_lt\_read}).  Every member is valid
(\isn{b87w\_seq\_valid}), a nonzero member lies above its successor,
and no term lies below the term $0$; with the reading
\isn{rga.sgcw\_reading} of the second component this is the first
statement at $\omega$, and the bound \isn{rga.b87c\_boundW} gives
the second.  Two controls: the bound of the second statement is
attained, at every $n$ by some $m$ with
$m + 1 = H_{c^n_\omega}(1)$ (\isn{rga.b87cw\_bound\_desc\_tight}),
and the test holds at the first step of every sequence, between
$s_q(n,1)$ and $s_q(n,0)$ (\isn{rga.b87cw\_desc\_live}).  These
proofs use no fact about the host's derivations and no soundness
theorem; the bound goes through the function $H$ at $\omega$ of this
subsection, and with it through the well-foundedness
\isn{otq\_wf\_cnt} of the own terms.

\paragraph{The two ports agree.}
The port of $a[z]$ to the OT terms and the port to the ported system
are two transcriptions of the same clauses, and the embedding
carries one to the other: for all OT terms $x$ and $z$,
\[
  e(x[z]) \;=\; e(x)[e(z)]
\]
(\isn{b87c\_emb\_fs}), by induction on $x$ with a case analysis on
the clauses.  Consequently $H_{e(a)}(n) = H_a(n)$ for every valid
countable OT term $a$ (\isn{b87c\_emb\_H}): by Lemma~3.6(a) on both
sides, each value is the least $k > n$ at which the iterate is $0$,
and $e$ carries iterates to iterates and only the term $0$ to $0$.

\paragraph{What the bound theorems do not state.}
The theorems are about the ports.  That the ports of $a[z]$, of the
terms $c^n_v$ and of $H$ are the clauses that the source prints is
established by reading, supported by the two tests above and by the
agreement of the two ports, and is labeled \lab{argued} in
\S\ref{sec:compare}.  No theorem of the development states
Theorem~4.0 for a classical theory, a classical theory, or the
passage from a proof in such a theory to the conclusion of
Theorem~4.0; these are cited or argued in \S\ref{sec:compare}.  At
every finite level and at $\omega$ the development proves Theorem~4.0
for a derivability predicate that it defines, and with it the
non-derivability of the termination and descent sentences for that
predicate (\S\ref{app:cmp-idv}, \S\ref{app:cmp-idw}; an earlier development at $v
= 1$ is in \S\ref{app:cmp-id1}).  For the descent forms the theorems of this
subsection state the bound and no separate theorem for the failure
of the conclusion of Theorem~4.0, which follows from the bound as
the third statement above follows from its bound.  No bound is
stated for the test of $\ltbh$; \S\ref{app:cmp-idv} reaches that
order at the levels $0$ and $1$ through the level-$1$ sequence.

\subsubsection{Section~4 of Buchholz 1987 at every finite level}
\label{app:cmp-idv}

This subsection gives the proofs behind \cref{thm:b87} at the finite
levels, behind the paragraph ``At every finite level'' of
\S\ref{app:cmp-prv}, and behind the statements about the
predicates $\idvp{v}$ and $\idup$ in \S\ref{sec:cmp-wfk} and
\S\ref{sec:cmp-wfw} on the
well-foundedness sentences.  The development carries out section~4
of~\cite{buchholz87independence} for every natural number $v$: the
infinitary system with the rules $\Omega_{u+1}$ for $u < v$, its cut
elimination and collapsing, the bound theorem, the embedding of a
finitary calculus with an axiom set, and Theorem~4.0 for the
derivability predicate $\idvp{v}$ that the calculus and the axiom
set define.  The theories are those of the sessions \isn{IDV\_Fin}
(the language, the calculus, the axiom set, the derivations inside
the calculus) and \isn{IDV\_Inf} (the infinitary system and the
theorems); the names of this subsection that begin with \isn{idv} or
\isn{idu} are declared at the top level.  Every result below is
\lab{hol} unless it carries another label; statements about the
print are cited with its page.  No result below is a statement about
a theory $\mathrm{ID}_v$.  \S\ref{app:cmp-id1} describes the earlier
development at $v = 1$, which is separate from this one: it has its
own language, its own two relations and its own predicate $\idprv$,
and nothing below uses a fact about its derivability relations.  The
two share the terms, the port of $a[z]$ (\isn{b87\_fs}) and of $H$
(\isn{b87c\_H}), the sets $T_u$ (\isn{ot\_T}), the sum $a + b$
(\isn{id1g\_add}), the relations $c \ll_k a$ (\isn{id1g\_ll}) and
$c \leqq_k a$ (\isn{id1s\_le}), and the source's Lemmas~3.1 to~3.8
about them, which are stated for every level and are cited below by
the source's numbers.  $D^m_v 0$ has $m + 1$ symbols $D_v$
(\isn{b87c\_D}), as in the source, and $\cmpdv{v}{a}{m} \Gamma$ is
the derivability relation of the infinitary system at the level $v$,
defined below; it is not a host of this paper.

\paragraph{Syntax.}
The development writes bound variables as de~Bruijn indices; this
subsection writes names.  Terms are those of \S\ref{app:cmp-id1}
(\isn{id1\_tm}).  Operator forms $\mathfrak A(X, Y, y, x)$
(\isn{idv\_op}) and formulas (\isn{idv\_fm}) are in negation normal
form, with the atoms that \S\ref{sec:compare} lists: relation atoms,
$N t$, and $P^{\mathfrak A}_s t$ and $P^{\mathfrak A}_{<s} t_0 t_1$
with a stage term $s$; an operator form has the relation atoms and
the atoms of $X$ and $Y$.  The source: ``A positive operator form is
a formula $\mathfrak A(X, Y, y, x)$ of $L(X, Y)$ in which only $X$,
$Y$, $y$, $x$ occur free and all occurrences of $X$ are
positive''~\cite[p.~144]{buchholz87independence}; this is the
well-formed operator form (\isn{idv\_opwf}).  The datatype has the
atoms $P^{\mathfrak A}$ and $P^{\mathfrak A}_<$ at every operator
form, and the axioms and the rule $(P^{\mathfrak A}_u)$ are
restricted to the well-formed ones.  The following notions of the
source are defined by recursion on formulas.
\begin{itemize}
\item The \emph{length} $|A|$ (\isn{idv\_len}): $|N t| = |\neg N t|
  = 0$; $|A| = 1$ for a relation atom, an atom
  $P^{\mathfrak A}_s t$ and their negations;
  $|P^{\mathfrak A}_{<s} t_0 t_1| = |\neg P^{\mathfrak A}_{<s} t_0
  t_1| = 2$; $|A \wedge B| = |A \vee B| = \max\{|A|, |B|\} + 1$;
  $|\forall x\,A| = |\exists x\,A| = |A| + 1$, the five clauses
  of~\cite[p.~144]{buchholz87independence}.
\item The relativization $A^N$ (\isn{idv\_rN}), as in
  \S\ref{app:cmp-id1}.
\item The set $\mathrm{Pos}_v$ (\isn{idv\_pos}).  The source defines
  it for $v < \omega$ by four clauses: ``1. All $L(N)$-formulas
  belong to $\mathrm{Pos}_v$.  2. All formulas $P^{\mathfrak A}_u
  t$, $(\neg)P^{\mathfrak A}_{<u} t_0 t_1$ with $u \le v$ belong to
  $\mathrm{Pos}_v$.  3. All formulas $\neg P^{\mathfrak A}_u t$ with
  $u < v$ belong to $\mathrm{Pos}_v$.  4. If $A$ and $B$ belong to
  $\mathrm{Pos}_v$, then the formulas $A \wedge B$, $A \vee B$,
  $\forall x A$, $\exists x A$ also belong to
  $\mathrm{Pos}_v$''~\cite[p.~145]{buchholz87independence}.  The
  port reads $u$ as the value of a closed stage term.
\item The set $L(N)_+$ (\isn{idv\_LNp}): the formulas with no
  predicate $P^{\mathfrak A}$ or $P^{\mathfrak A}_<$ and no atom
  $\neg N t$~\cite[p.~148]{buchholz87independence}.
\end{itemize}
For a number $u$ and a numeral $n$, $\mathfrak A^N_u(P^{\mathfrak
A}_u, n)$ is $\mathfrak A$ with $y$ replaced by the numeral of $u$,
$x$ by $n$, every $X t$ by $P^{\mathfrak A}_u t$ and every
$Y t_0 t_1$ by $P^{\mathfrak A}_{<u} t_0 t_1$, and with the
quantifiers restricted to $N$ (\isn{idv\_opinst}).  The source's
remark on positivity, ``If $P^{\mathfrak A}_u t \in \mathrm{Pos}_v$,
then also $\mathfrak A_u(P^{\mathfrak A}_u, t) \in
\mathrm{Pos}_v$''~\cite[p.~145]{buchholz87independence}, is proved
in the form that the proofs use: for a well-formed $\mathfrak A$ and
$u \le v$, the formula $\mathfrak A^N_u(P^{\mathfrak A}_u, n)$ lies
in $\mathrm{Pos}_v$ (\isn{idv\_remark}).  A sentence without $N$ and
without the predicates $P^{\mathfrak A}$, $P^{\mathfrak A}_<$ is
true or false in $\mathbb{N}$ (\isn{idv\_true}).

\paragraph{The infinitary system and its levels.}
The source defines one relation (``$\Gamma$ is derivable with order
$a \in T$ and cutdegree
$m \in \mathbb{N}$''~\cite[p.~145]{buchholz87independence}) by an
iterated inductive definition: the rule $\Omega_{u+1}$ has a premise
for every derivation with an order in $T_u$, and these derivations
are defined before.  HOL has no inductive definition that refers to
itself in the hypothesis of a premise, so the development stacks the
levels.  One inductive predicate (\isn{idv\_Dp}) has the rules of
\cref{fig:idvrules} and two parameters: a family of \emph{lower
relations}, which the rule $\Omega_{u+1}$ reads at $u$ in its second
premise, and the set of the numbers $u$ for which the rule
$\Omega_{u+1}$ is present.  A recursion on $v$ (\isn{idv\_Lo})
supplies, at $v$, the relations of the levels below $v$ as lower
relations, and $\cmpdv{v}{a}{m} \Gamma$ (\isn{idv\_D}) is the
predicate with these lower relations and the rules $\Omega_{u+1}$
for $u < v$.  So
\[
  \cmpdv{v}{}{}\ \text{ is the least relation closed under the rules
  of \cref{fig:idvrules}, with $\Omega_{u+1}$ for $u < v$ reading
  $\cmpdv{u}{}{}$}
\]
(\isn{idv\_D\_unf}); the level $0$ has no Omega rule.  The
\emph{stage lemma} says that the levels are the stages of one
relation, as in the source:
\[
  \text{for } a \in T_u \text{ and } u \le v:\qquad
  \cmpdv{v}{a}{m} \Gamma \quad\text{exactly when}\quad
  \cmpdv{u}{a}{m} \Gamma
\]
(\isn{idv\_cstage}).  From left to right it is an induction on the
derivation: a rule $\Omega_{w+1}$ in it has an order $a$ with
$\mathrm{dom}(a) = T_w$, and for $a \in T_u$ this gives $w < u$, so
the rule is present at the level $u$; the side relation $\ll$ keeps
orders in $T_u$ (\isn{idv\_ll\_T}).  From right to left the level
$v$ has more rules.  The \emph{basic inferences} (\isn{idv\_bas}) are
those of \S\ref{app:cmp-id1} and two more,
\[
  (P^{\mathfrak A}_{<u})\ \ P^{\mathfrak A}_j n \vdash
     P^{\mathfrak A}_{<u} j n, \qquad
  (\neg P^{\mathfrak A}_{<u})\ \ \neg P^{\mathfrak A}_j n \vdash
     \neg P^{\mathfrak A}_{<u} j n, \qquad\text{if } j < u
\]
\cite[p.~145]{buchholz87independence}, and the side relation
$c \ll_\Gamma a$ is the source's, $c \ll_k a$ with
``$k := \max(\{2\} \cup \{3n : \neg Nn \in
\Gamma\})$''~\cite[p.~145]{buchholz87independence} (\isn{idv\_kG}).

\begin{figure}[H]
\small
\begin{tabular}{@{}p{0.11\linewidth}p{0.85\linewidth}@{}}
\toprule
(Ax1) & $\cmpdv{v}{a}{m} \Gamma, A$ if $A$ is a true sentence
  $R(t_1, \ldots, t_n)$ or $\neg R(t_1, \ldots, t_n)$, or $A$ is
  $0 \in N$, or $A$ is $\neg P^{\mathfrak A}_{<u} j n$ with
  $u \le j$\\
(Ax2) & $\cmpdv{v}{a}{m} \Gamma, \neg A, A$ if $A$ is $n \in N$ or
  $P^{\mathfrak A}_u n$\\
(Bas) & if $(A_i)_{i \in I} \vdash A$ is a basic inference with
  $A \in \Gamma$ and $\cmpdv{v}{a}{m} \Gamma, A_i$ for all
  $i \in I$, then $\cmpdv{v}{a+1}{m} \Gamma$\\
$(P^{\mathfrak A}_u)$ & if $\cmpdv{v}{a}{m} \Gamma,\ n \in N \wedge
  \mathfrak A^N_u(P^{\mathfrak A}_u, n)$ and
  $P^{\mathfrak A}_u n \in \Gamma$, with $\mathfrak A$ well-formed,
  then $\cmpdv{v}{a+3}{m} \Gamma$\\
(Cut) & if $\cmpdv{v}{a}{m} \Gamma, \neg C$ and
  $\cmpdv{v}{a}{m} \Gamma, C$ and $|C| < m$, then
  $\cmpdv{v}{a+1}{m} \Gamma$\\
$(\Omega_{u+1})$ & for $u < v$: if $\mathrm{dom}(a) = T_u$ and
  $\cmpdv{v}{a[1]}{m} \Gamma, P^{\mathfrak A}_u n$, and
  $\cmpdv{v}{a[z]}{m} \Delta, \Gamma$ for all $z \in T_u$ and all
  finite sets $\Delta$ of sentences in $\mathrm{Pos}_u$ with
  $\cmpdv{u}{z}{1} \Delta, P^{\mathfrak A}_u n$, then
  $\cmpdv{v}{a}{m} \Gamma$\\
$(\ll)$ & if $\cmpdv{v}{b}{m} \Gamma$ and $b \ll_\Gamma a$, then
  $\cmpdv{v}{a}{m} \Gamma$\\
\bottomrule
\end{tabular}
\caption{The rules of the infinitary system at the level $v$
(\isn{idv\_D}), after~\cite[p.~146]{buchholz87independence}.
$\Gamma$ and $\Delta$ are finite sets of formulas, $\Gamma, A$ is
$\Gamma \cup \{A\}$, the cut formula $C$ is a sentence, $u$ and $j$
are numbers written as numerals in the stage places, and $n$ is a
numeral.  The premise of $(\Omega_{u+1})$ that ranges over
derivations reads the relation of the level $u$.}
\label{fig:idvrules}
\end{figure}

\paragraph{Structural lemmas, cut elimination and collapsing.}
The statements of this paragraph are the source's 4.1 to~4.8~\cite[pp.~145--149]{buchholz87independence},
for the relations $\cmpdv{v}{}{}$.

\medskip
\noindent\textbf{Lemmas~4.1 to~4.3} (\isn{idv\_l41a},
\isn{idv\_l41b}; \isn{idv\_l42a}, \isn{idv\_l42b}, \isn{idv\_l42c};
\isn{idv\_inv}, \isn{idv\_l43\_and1}, \isn{idv\_l43\_and2},
\isn{idv\_l43\_all}, \isn{idv\_l43\_Pl}, \isn{idv\_l43\_NPl}).
\lab{hol}
\emph{The relation $\ll_\Gamma$ is kept when $\Gamma$ grows, and it
is the same with and without $0 \notin N$ in $\Gamma$.  If
$\cmpdv{v}{a}{m} \Gamma$, then $\cmpdv{v}{a}{k} \Delta$ for
$m \le k$ and $\Gamma \subseteq \Delta$, and
$\cmpdv{v}{c+a}{m} \Gamma$; and
$\cmpdv{v}{a}{m} \Gamma, 0 \notin N$ gives $\cmpdv{v}{a}{m} \Gamma$.
Inversion: if $(A_i)_{i \in I} \vdash A$ is a basic inference
$(\wedge)$, $(\forall^\infty)$, $(P^{\mathfrak A}_{<u})$ or
$(\neg P^{\mathfrak A}_{<u})$, then $\cmpdv{v}{a}{m} \Gamma, A$
gives $\cmpdv{v}{a}{m} \Gamma, A_i$ for every $i \in I$.}

\pfsketch
As at level~$1$: Lemma~4.1 from Lemma~3.4(a), and 4.2 and 4.3 by
induction on the derivation, with inversion proved once for a
compound formula and any set that meets the premises of every basic
inference with that conclusion (\isn{idv\_inv}).  The inversion of a
disjunction, to both disjuncts at once, comes from the same lemma
(\isn{idv\_inv\_or}) and is used in the proofs of 4.8 and of the
embedding.

\medskip
\noindent\textbf{Lemma~4.4, reduction} (\isn{idv\_l44}).
\lab{hol}
\emph{Let $C$ be a sentence with $|C| \le m$ of one of the shapes
$A \vee B$, $\exists x\,A(x)$, $P^{\mathfrak A}_{<u} j n$,
$\neg P^{\mathfrak A}_u n$, or a false sentence $R(\ldots)$ or
$\neg R(\ldots)$.  If $\cmpdv{v}{a}{m} \Gamma_0, \neg C$ and
$\cmpdv{v}{b}{m} \Gamma, C$, then
$\cmpdv{v}{a+b}{m} \Gamma_0, \Gamma$.}

\pfsketch
Induction on the second derivation; the shapes are those of the
source~\cite[p.~147]{buchholz87independence}.  Where the last
inference is a basic inference with conclusion $C$, inversion of the
first derivation at $\neg C$ gives the premise for a cut on a
shorter formula.  For $C = P^{\mathfrak A}_{<u} j n$ with $j < u$,
the inversion of $\neg P^{\mathfrak A}_{<u} j n$ gives
$\neg P^{\mathfrak A}_j n$ and the cut is on $P^{\mathfrak A}_j n$,
of length $1 < 2$; this is why the source gives the atoms of
$P^{\mathfrak A}_<$ the length $2$.

\medskip
\noindent\textbf{Theorem~4.5, cut elimination} (\isn{idv\_l45}).
\lab{hol}
\emph{For every number $\rho$: if $\cmpdv{v}{a}{m+1} \Gamma$ with
$a \in T_\rho$ and $m > 0$, then $\cmpdv{v}{D_\rho a}{m} \Gamma$.}

\pfsketch
Induction on the derivation, as at level~$1$.  A rule
$(\Omega_{u+1})$ in a derivation with an order in $T_\rho$ has
$u < \rho$, and the order $D_\rho a$ again has domain $T_u$ with
$(D_\rho a)[z] = D_\rho (a[z])$, so the rule is applied again.  The
iteration from the cut degree $m + i$ to $m$ is
\isn{idv\_l45\_it}.

\medskip
\noindent\textbf{Theorem~4.6, collapsing} (\isn{idv\_l46}).
\lab{hol}
\emph{For all numbers $v$ and $\nu$: if $\cmpdv{\nu}{a}{1} \Gamma$
and $\Gamma$ consists of sentences in $\mathrm{Pos}_v$, then
$\cmpdv{\nu}{D_v a}{1} \Gamma$.}

\pfsketch
The source introduces the theorem with the sentence ``The following
theorem shows that if $\Gamma \subseteq \mathrm{Pos}_v$ is derivable
with cutdegree $1$, then one can eliminate all
$\Omega_{u+1}$-inferences with $u \ge v$ from the derivation of
$\Gamma$''~\cite[p.~148]{buchholz87independence}.  The proof is an
induction on the derivation; a cut of degree $1$ has a cut formula
$t \in N$, which lies in $\mathrm{Pos}_v$ with its dual, and the
rule $(P^{\mathfrak A}_u)$ keeps the set positive by the remark on
positivity.  At a rule $(\Omega_{u+1})$ the source distinguishes two
cases, and the development proves both.
\emph{Case~1, $u < v$.}  The formula $P^{\mathfrak A}_u n$ lies in
$\mathrm{Pos}_v$, and so does every set $\Delta$ of sentences in
$\mathrm{Pos}_u$.  The induction hypothesis applies to all premises,
the order $D_v a$ has domain $T_u$ with $(D_v a)[z] = D_v (a[z])$,
and the rule $(\Omega_{u+1})$ is applied again: Omega rules below
$v$ stay.
\emph{Case~2, $v \le u$.}  The first premise
$\cmpdv{\nu}{a[1]}{1} \Gamma, P^{\mathfrak A}_u n$ is a set of
sentences in $\mathrm{Pos}_u$, since $v \le u$.  The induction
hypothesis, taken at the collapsing index $u$, gives a derivation of
it with the order $z := D_u (a[1]) \in T_u$, and by the stage lemma
this is a derivation of the level $u$.  The second premise at this
$z$ and $\Delta := \Gamma$ gives $\cmpdv{\nu}{a[z]}{1} \Gamma$; the
induction hypothesis at the index $v$ applies to it, and
$D_v (a[z]) = (D_v a)[0] \ll_\Gamma D_v a$ by Lemma~3.4(b), the
domain of $D_v a$ being the numbers in this case.  The rule is gone.
The induction hypothesis is therefore used at two collapsing indices,
which the statement for all $v$ at once provides.  One step is
proved as a lemma of its own: at the rule $(P^{\mathfrak A}_u)$, in
4.5 and in 4.6, the passage from the collapsed order of the premise
to the collapsed order of $a + 3$ goes through $a + 2$
(\isn{idv\_prl\_step}), because at $v = 0$ the source's Lemma~3.5(d)
carries the condition $a \neq 0$.  A control exhibits a
derivation at the level $2$ that uses the rule $\Omega_2$ and is
collapsed at $v = 2$ by case~1 and at $v = 0$ by case~2
(\isn{idv\_l46\_ctrl}); every premise of its $\Omega$ rule is an
instance of (Ax1).

\medskip
\noindent\textbf{Lemma~4.7 and Theorem~4.8, the bound}
(\isn{idv\_l47}, \isn{idv\_l48}).
\lab{hol}
\emph{Let $\Gamma$ be a finite set of sentences in $L(N)_+$, let
$n \ge 2$ and $3i \le n$ for the numbers $i$ of a list $I$.  If
$\cmpdv{\nu}{a}{1} \{i \notin N : i \in I\}, \Gamma$, then $\Gamma$
has a member that is true in $\mathbb{N}$ when $N$ is read as
$\{i : 3i < H_{D_0 a}(n)\}$.  Let $\varphi(x,y)$ be built from
relation atoms and their negations by $\wedge$, $\vee$ and
$\exists$, with only $x$ and $y$ free, and let $m \neq 0$.  If
$\cmpdv{\nu}{D^m_v 0}{1} (\forall x\,\exists y\,\varphi(x,y))^N$,
then there is a $p$ such that for every $n \ge p$ some
$k < H_{D_0 D^n_v 0}(1)$ has $\varphi(n,k)$ true.}

\pfsketch
4.7 is the printed induction on the
derivation~\cite[pp.~148--149]{buchholz87independence}, at every
level (\isn{idv\_l47\_gen}).  The rule $(P^{\mathfrak A}_u)$ and the
basic inferences for $P^{\mathfrak A}_<$ have no instance in such a
set, and a cut of degree $1$ is on a formula $t \in N$.  At a rule
$(\Omega_{u+1})$ the proof collapses the first premise by 4.6 at
the index $u$, passes to the level $u$ by the stage lemma at
$z := D_u (a[1])$, takes the second premise at this $z$ and
$\Delta := \Gamma$, and uses $D_0 (a[z]) = (D_0 a)[0] \ll_0 D_0 a$.
4.8 inverts the universal quantifier at the numeral $n$ and the
disjunction $n \notin N \vee \ldots$, applies 4.7 with the one
formula $n \notin N$ at $3n + 2$, and bounds the resulting value of
$H$ by Lemmas~3.6(c) and~3.8, with $p := m + 2$ as in the print.
The source states 4.8 for
$v \le \omega$~\cite[p.~149]{buchholz87independence}; here $v$ is a
natural number.

\paragraph{The embedding lemmas.}
The source abbreviates $\tilde k := D^{k+2}_v 0$ and writes
$a \to_n b$ for a chain of $n$ steps $c + 1 \leqq_2 c'$ from $a$ to
$b$~\cite[p.~149]{buchholz87independence}; the ports are
\isn{idv\_kb} and \isn{idv\_arr}, with the level $\nu$ of the
relation in the place of $v$.  In a statement at the level $\nu$,
$\tilde k$ is $D^{k+2}_\nu 0$.

\medskip
\noindent\textbf{Lemmas~4.9 to~4.11} (\isn{idv\_l49a},
\isn{idv\_l49b}; \isn{idv\_l410}; \isn{idv\_l411}).
\lab{hol}
\emph{$\tilde k \ll_1 \widetilde{k+1}$ and
$\tilde k \to_6 \widetilde{k+1}$.  For every sentence $A$ with
$k = |A|$: $\cmpdv{\nu}{\tilde k}{0} \neg A, A$.  For every formula
$F(x)$ with only $x$ free, $k = |F|$ and every numeral $n$:
$\cmpdv{\nu}{\tilde k + D_0 1}{0} \neg F(0), \neg G, n \notin N,
F(n)$, where $G$ is $\forall x\,(x \notin N \vee \neg F(x) \vee
F(x'))$.}

\pfsketch
4.9 from Lemmas~3.1 to~3.5.  4.10 by induction on $A$: each
connective takes a bounded number of basic inferences, and 4.9(b)
pays for them in the order.  For the atoms the source says ``If $A$ is atomic,
then $\vdash^{\tilde k}_0 \neg A, A$ by (Ax1) or
(Ax2)''~\cite[p.~150]{buchholz87independence}.  This covers the
relation atoms (one of $A$, $\neg A$ is true), $n \in N$,
$P^{\mathfrak A}_u n$, and $P^{\mathfrak A}_{<u} j n$ with
$u \le j$; for $P^{\mathfrak A}_{<u} j n$ with $j < u$ neither axiom
applies, and the development derives the pair from (Ax2) at
$P^{\mathfrak A}_j n$ by the two basic inferences for
$P^{\mathfrak A}_<$ (\isn{idv\_l410\_Pl}).  4.11 is the printed
induction on $n$, with the order $\tilde k + 3n$ and 4.10 at each
step~\cite[p.~150]{buchholz87independence}.

\medskip
\noindent\textbf{Lemma~4.12 and its Proposition} (\isn{idv\_l412},
\isn{idv\_l412\_prop}).
\lab{hol}
\emph{Let $u \le \nu$, let $F(x)$ have only $x$ free, $k = |F|$, and
let $G$ be $\forall x\,(x \notin N \vee \neg\mathfrak A^N_u(F, x)
\vee F(x))$.  For a formula $A$, let $A^*$ be $A$ with every atom
$P^{\mathfrak A}_u t$ replaced by $F(t)$ and every
$\neg P^{\mathfrak A}_u t$ by $\neg F(t)$.  If
$\cmpdv{u}{a}{1} \Gamma_0, \Gamma$ and $\Gamma_0 \cup \Gamma
\subseteq \mathrm{Pos}_u$, then
$\cmpdv{\nu}{\tilde k + a}{1} \Gamma_0, \neg G, \Gamma^*$.  In
particular, if $\cmpdv{u}{a}{1} \Delta, P^{\mathfrak A}_u n$ and
$\Delta \subseteq \mathrm{Pos}_u$, then
$\cmpdv{\nu}{\tilde k + a}{1} \Delta, \neg G, F(n)$.}

\pfsketch
Induction on the derivation at the level $u$
(\isn{idv\_l412\_gen}), with the cases of the
print~\cite[p.~151]{buchholz87independence}.  An instance of (Ax1)
or (Ax2) stays one, because $\neg P^{\mathfrak A}_u t$ does not
occur in a set that is positive at $u$.  At the rule
$(P^{\mathfrak A}_u)$ with the principal formula
$P^{\mathfrak A}_u j$ in $\Gamma$, the induction hypothesis gives
$j \in N \wedge \mathfrak A^N_u(F, j)$ in the place of the premise;
the instance of $\neg G$ at $j$ is $j \in N \wedge
(\mathfrak A^N_u(F, j) \wedge \neg F(j))$ (\isn{idv\_G\_inst}), and
4.10 for $F(j)$ closes the case.  The other rules pass the induction
hypothesis through: the same rule with another principal formula
keeps the set positive by the remark on positivity, a cut of degree
$1$ has no atom to replace, the bound of the side relation $\ll$
does not decrease under the replacement (\isn{idv\_kG\_star}), and
the basic inferences for $P^{\mathfrak A}_<$ have premises at stages
$j < u$, which the replacement keeps.  A rule $(\Omega_{w+1})$ in
the derivation has $w < u$ and is applied again, its premises over
derivations being those of the level $w$, which the replacement does
not touch.  The source states the Proposition with $a \in T_u$ and
derives $w < u$ from it (``Since $a \in T_u$, we have
$w < u$''~\cite[p.~151]{buchholz87independence}); the development
takes the derivation at the level $u$, where $w < u$ holds by the
definition of the level, and has no hypothesis on $a$.  By the stage
lemma the two forms agree on orders in $T_u$.

\medskip
\noindent\textbf{Lemma~4.13} (\isn{idv\_l413}).
\lab{hol}
\emph{Let $u < \nu$, and $F$, $k$, $G$ as in 4.12.  Then
$\cmpdv{\nu}{\tilde k + D_{u+1} 0}{1} \neg G, \neg P^{\mathfrak A}_u
n, F(n)$.}

\pfsketch
One rule $(\Omega_{u+1})$, which is present because $u < \nu$.  The
order $b := \tilde k + D_{u+1} 0$ has domain $T_u$ and
$b[z] = \tilde k + z$~\cite[p.~151]{buchholz87independence}.  The
first premise contains $\neg P^{\mathfrak A}_u n$ and
$P^{\mathfrak A}_u n$ and is an instance of (Ax2).  For the second,
let $z \in T_u$ and $\Delta \subseteq \mathrm{Pos}_u$ with
$\cmpdv{u}{z}{1} \Delta, P^{\mathfrak A}_u n$; Lemma~4.12 gives
$\cmpdv{\nu}{\tilde k + z}{1} \Delta, \neg G, F(n)$.  This lemma is
the one place where an Omega rule is introduced, and it is why the
axiom $(P^{\mathfrak A}.2)$ at the stage $u$ is embedded at the
levels above $u$ only.  A control instantiates it at the level $2$
and the stage $1$ (\isn{idv\_l413\_ctrl}).

\paragraph{The finitary calculus, the axioms and Theorem~4.0.}
The calculus (\isn{idv\_pl1}) and the axiom set (\isn{idv\_ax}) are
those of \S\ref{sec:compare}; the rule for $\forall$ takes an
eigenvariable, the rule for $\exists$ an arbitrary term, and the
cut rule has no restriction.  Every axiom is a sentence of
$L_{\mathrm{ID}}$ (\isn{idv\_ax\_sent}, \isn{idv\_ax\_LID}), every
axiom satisfies $\idvp{v}$ (\isn{idv\_prv\_ax}), and $\idvp{v}$ is
closed under cuts with sentences that satisfy it
(\isn{idv\_prv\_cuts}, \isn{idv\_prv\_mp}): from derivations of
$B_1, \ldots, B_r$ and a derivation of
$\{A, \neg B_1, \ldots, \neg B_r, \neg C_1, \ldots, \neg C_s\}$ with
axioms $C_j$, a derivation for $A$.  All derivations ``inside the
calculus'' below are applications of this closure to an explicit
derivation of the calculus.

\medskip
\noindent\textbf{Proposition~2} (\isn{idv\_prop2},
\isn{idv\_prop2\_sent}).
\lab{hol}
\emph{If the calculus derives $\Gamma$, then there are $k$ and $M$
such that for every $d$ that bounds the free variables of $\Gamma$
and every assignment $\sigma$ of numerals to the variables:
$\cmpdv{\nu}{\tilde k}{M} \sigma(x_0) \notin N, \ldots,
\sigma(x_{d-1}) \notin N, (\Gamma\sigma)^N$.}

\pfsketch
Induction on the derivation in the calculus, the same $k$ and $M$
for all $\sigma$.  The axiom case is 4.10; $\wedge$, $\vee$ are
basic inferences; the rule for $\forall$ uses $(\forall^\infty)$
over the instances of the eigenvariable; the rule for $\exists$
evaluates the witness term under $\sigma$ to a numeral $k_0$,
derives $k_0 \in N$ from an axiom by the basic inference for the
successor, as in the printed cases~4.1 and~4.2, and applies the
basic inference for $\exists$; a cut becomes a cut, and $M$ exceeds
the lengths of the relativized cut formulas.  The source: ``By PL1 we denote
Tait's calculus for first-order predicate logic in the language
$L_{\mathrm{ID}}$ (cf.~[8]).  If $\Gamma(v_1, \ldots, v_m)$ is
derivable in PL1, then there exists $k \in \mathbb{N}$ such that
$\vdash^{\tilde k}_0 i_1 \notin N, \ldots, i_m \notin N,
\Gamma(i_1, \ldots, i_m)^N$ for all $i_1, \ldots, i_m \in
\mathbb{N}$''~\cite[p.~152]{buchholz87independence}.  The cut
degree $0$ of the print belongs to a calculus without cut; the
development's calculus has the cut rule and unrestricted witnesses,
and its Proposition~2 has a cut degree $M$ that depends on the
derivation.  A variable that occurs in a witness term and not in the
conclusion is sent to $0$ by the closing assignment
(\isn{idv\_rm0}), where $0 \notin N$ is removed by Lemma~4.2(c).

\medskip
\noindent\textbf{Proposition~1} (\isn{idv\_prop1}).
\lab{hol}
\emph{For every axiom $B$ of the level $v$ and every $\nu \ge v$
there is a $k$ with $\cmpdv{\nu}{\tilde k}{1} B^N$.}

\pfsketch
The source: ``For every mathematical axiom $A(v_1, \ldots, v_m)$ of
$\mathrm{ID}_v$ there exists $k \in \mathbb{N}$ such that
$\vdash^{\tilde k}_1 A(i_1, \ldots, i_m)^N$ for all
$i_1, \ldots, i_m \in
\mathbb{N}$''~\cite[p.~152]{buchholz87independence}.  The
development proves each family at its closed instances and then
closes universally, each quantifier costing three steps of
4.9 (\isn{idv\_allc\_kb}).  The six families:
\begin{itemize}
\item \emph{Arithmetic} (\isn{idv\_ax\_qfR}): a true quantifier-free
  sentence over relation atoms is derived from its true literals,
  which are instances of (Ax1), by the basic inferences for $\wedge$
  and $\vee$.  The source's case~2 reads ``For any other axiom of PA
  the assertion is trivial''~\cite[p.~152]{buchholz87independence}.
\item \emph{Induction} (\isn{idv\_ax\_ind}): Lemma~4.11 at $F^N$,
  the source's case~1.
\item \emph{$(P^{\mathfrak A}.1)$} (\isn{idv\_ax\_p1}): at numerals
  $u$ and $n$, (Ax2) at $n \in N$, Lemma~4.10 for
  $\mathfrak A^N_u(P^{\mathfrak A}_u, n)$, the basic inference for
  $\wedge$ and one rule $(P^{\mathfrak A}_u)$; the source's case~5.  No
  Omega rule occurs, so the family is embedded at every level.
\item \emph{$(P^{\mathfrak A}.2)$ at a stage $u < v$}
  (\isn{idv\_ax\_p2}): Lemma~4.13, which uses $u < \nu$; the
  source's case~3, with its estimate of the order,
  ``$D_{u+1} 0 \leqq_0 D_v 0 \ll_0
  \tilde k$''~\cite[p.~152]{buchholz87independence}.  The formula
  $F^N$ contains $N$, so the lemmas are applied at formulas outside
  $L_{\mathrm{ID}}$, as in the source.
\item \emph{$(P^{\mathfrak A}_<)$} (\isn{idv\_pl\_inst}): at
  numerals $y = a$, $x_0 = b$, $x_1 = c$: if $b < a$, by the two
  basic inferences for $P^{\mathfrak A}_<$ over (Ax2) at
  $P^{\mathfrak A}_b c$ and by (Ax1) at the true atom $b < a$; if
  $a \le b$, by (Ax1) at $\neg P^{\mathfrak A}_{<a} b c$ and at the
  true atom $\neg (b < a)$; the source's case~6 is ``Left
  to the reader''~\cite[p.~152]{buchholz87independence}.
\item \emph{Equality} (\isn{idv\_eq\_kb}): at numerals, either the
  two numerals differ and the negated equality atom is an instance
  of (Ax1), or they are the same numeral and the rest is an instance
  of 4.10.
\end{itemize}
The source's case~4, the axiom $(P^{\mathfrak A}.2)$ of
$\mathrm{ID}_\omega$, has no counterpart at the finite levels; \S\ref{app:cmp-idw} treats it.

\medskip
\noindent\textbf{Theorem~4.14 and Theorem~4.0} (\isn{idv\_l414},
\isn{idv\_l414\_1}, \isn{idv\_thm40}).
\lab{hol}
\emph{If $\idvp{v}(A)$, then $\cmpdv{v}{\tilde k}{k} A^N$ for some
$k$, and $\cmpdv{v}{D^j_v 0}{1} A^N$ for some $j \neq 0$.  If
$\idvp{v}(\forall x\,\exists y\,\varphi(x,y))$ with $\varphi$ as in
4.8, then there is a $p$ such that for every $n \ge p$ some
$k < H_{D_0 D^n_v 0}(1)$ has $\varphi(n,k)$ true.}

\pfsketch
The source: ``Suppose $\mathrm{ID}_v \vdash A$ ($A$ closed).  Then
$\mathrm{PL1} \vdash \neg(A_1 \wedge \cdots \wedge A_n), A$ where
every $A_i$ is the universal closure of an axiom of
$\mathrm{ID}_v$''~\cite[p.~153]{buchholz87independence}; the
definition of $\idvp{v}$ has this form, with the set
$\{A, \neg A_1, \ldots, \neg A_r\}$.  Proposition~2 embeds the
derivation, Proposition~1 at $\nu = v$ embeds each axiom, and one
cut per axiom removes the formulas $\neg A_i^N$
(\isn{idv\_cuts}); 4.9 brings the orders to one $\tilde k$.  The
source states 4.14 with the order $D^k_v 0$ and the cut degree
$k$~\cite[p.~151]{buchholz87independence}; the development states
the form that the proof produces, $\tilde k = D^{k+2}_v 0$ at the
degree $k$, and then lowers the degree to $1$ by 4.5 at
$\rho = v$, iterated (\isn{idv\_l414\_1}).  Theorem~4.0 is 4.8
applied to this derivation: ``By combining the Theorems 4.14, 4.5,
4.8 we obtain Theorem~4.0''~\cite[p.~153]{buchholz87independence}.

\paragraph{The sentences and the derivations inside the calculus.}
The matrices are relation symbols, so each sentence below is a
sentence of $L_{\mathrm{ID}}$ without the predicates
$P^{\mathfrak A}$.  The termination sentence at $v$ is
$\forall x\,\exists y\ R_v(x,y)$ (\isn{idv\_B87S}), with $R_v$ the
symbol of $f_v(n,j) = 0$ (\isn{idv\_RB87}), and its shifted form is
$\forall x\,\exists j\,\exists m\,(m' = j \wedge R_v(x', m))$
(\isn{idv\_B87T}, an instance of \isn{idv\_Tsh}).  Theorem~4.0 is
about the bound $H_{D_0 D^n_v 0}(1)$ at the argument $n$, and the
bound theorems of \S\ref{app:cmp-bound} are about the sequence at
$n + 1$ and the index $m$ with $m + 1 = j$; three derivations
inside the calculus connect the plain sentences with the forms that
fall under the two.
\begin{itemize}
\item \emph{The shift} (\isn{idv\_shift}): for every binary
  relation symbol $P$, if $\idvp{v}(\forall x\,\exists y\ P(x,y))$
  then $\idvp{v}(\forall x\,\exists j\,\exists m\,(m' = j \wedge
  P(x', m)))$.  The derivation instantiates the hypothesis at $x'$
  and takes $j := m'$, with the true closure $\forall x\,(x = x)$.
\item \emph{Instantiation} (\isn{idv\_prv\_inst}): if
  $\idvp{v}(\forall x\,A(x))$ then $\idvp{v}(A(c))$ for every
  numeral $c$.
\item \emph{Pairing} (\isn{idv\_pair}): if
  $\idvp{w}(\forall x\,\exists y\ P(x,y))$ then
  $\idvp{w}(\forall n\,\exists y\ P_w(n,y))$, where $P_w(n,y)$ is
  the symbol of the relation $P(\langle w,n\rangle, y)$.  The
  derivation takes the value $x$ of the pairing function at the
  numeral of $w$ and $n$ from the derived totality of that function
  (below), instantiates the hypothesis at $x$, and passes from
  $P(x,y)$ to $P_w(n,y)$ by a true quantifier-free closure over the
  graph of the pairing function (\isn{idv\_ax\_pair\_Q}).
\end{itemize}
\lab{hol} With these: neither the plain nor the shifted termination
sentence satisfies $\idvp{v}$ (\isn{idv\_not\_B87}; the shifted one
by Theorem~4.0 against \isn{rga.b87c\_not\_thm40}, the plain one by
the shift); neither the sentence over pair codes nor the shifted
ternary sentence satisfies $\idup$ (\isn{idu\_not\_B87U}, with the
sentences \isn{idu\_B87SU} and \isn{idu\_B87TU}; at a level $w$ the
first by pairing and the shift, the second by instantiation at the
numeral of $w$, against \isn{rga.b87c\_not\_thm40\_uni}); neither
the plain nor the shifted descent sentence at $k$ satisfies
$\idvp{k}$ (\isn{idv\_not\_desc}, against
\isn{rga.b87c\_bound\_desc}); and neither descent sentence of the
uniform sequence satisfies $\idup$ (\isn{idu\_not\_descU}, against
\isn{rga.b87c\_bound\_descU}).  The plain forms follow because each
bridge is a derivation inside $\idvp{v}$: if the plain sentence
satisfied the predicate, so would the form under Theorem~4.0.
\lab{argued} That the same bridges are provable in the print's
Peano Arithmetic is not used: the non-derivability of the plain
sentences is a theorem about $\idvp{v}$, and it passes to
$\mathrm{ID}_v$ by the containment that \S\ref{sec:compare} argues.

\paragraph{The derived totality and theorem~(W).}
\lab{hol} For every primitive recursive index $I$ of a binary
function, with $G_I$ the symbol of its graph,
\[
  \idvp{v}\bigl(\forall x\,\forall y\,\exists z\ G_I(x,y,z)\bigr)
\]
(\isn{idv\_prv\_Tot}).  The proof is an induction on the index.  An
initial function has a term for its value, and the witness rule of
the calculus takes it (\isn{idv\_prv\_Tot\_wit}); a composition
chains the totality sentences of its parts through true
quantifier-free closures over the graphs
(\isn{idv\_prv\_Tot\_sub}); a primitive recursion uses an induction
axiom on the recursion argument, at a formula that says that the
value exists, with the recursion equations as true quantifier-free
closures (\isn{idv\_prv\_Tot\_rec}).  The axiom set has no totality
family.

\medskip
\noindent\textbf{Theorem~(W)} (\isn{idv\_W}, \isn{idu\_W}).
\lab{hol}
\emph{For every relation symbol $R$, every primitive recursive
index $s$ and every $v$: if
$\idvp{v}\bigl(\mathrm{TI}(R, F^{R,s}_0)\bigr)$, then
$\idvp{v}\bigl(\forall n\,\exists j\ N^{R,s}(n,j)\bigr)$, with
$\mathrm{TI}$ (\isn{idv\_TI}), $F^{R,s}_0$ (\isn{idv\_F0}) and
$N^{R,s}$ (\isn{idv\_ND}) as in \S\ref{sec:compare}; and the same
for $\idup$.}

\pfsketch
One explicit derivation of the calculus (\isn{idv\_W\_pl1}) of the
set that consists of the conclusion, the negated induction sentence,
the negated totality sentence of $s$, and the negation of the
closure
\[
  \forall n\,\forall j\,\forall x\,\forall x^*\,
  \bigl(s(n,j) \neq x \vee s(n,j') \neq x^* \vee N^{R,s}(n,j) \vee
     R(x^*, x)\bigr),
\]
which is true by the definition of $N^{R,s}$ and so an axiom of the
first family (\isn{idv\_Q}).  The negated induction sentence is the
conjunction of ``$F^{R,s}_0$ is progressive'' and
$\exists x\,\neg F^{R,s}_0(x)$.  The second conjunct is refuted
from the conclusion's negation at the sequence $n$: instantiate at
$x := s(n,0)$, which totality provides.  The first is derived:
given $x$ with the hypothesis for all $y$ with $R(y,x)$, and given
$n$, $j$ with $s(n,j) = x$, totality provides $x^* = s(n,j')$; by
the closure, either $N^{R,s}(n,j)$, which is the wanted index, or
$R(x^*, x)$, and then the hypothesis at $y := x^*$, instantiated at
$n$ and $j'$, gives an index.  The closure under cuts turns the
derivation into the implication between the two statements about
$\idvp{v}$.

\lab{hol} The induction sentences then inherit non-derivability.
From an induction sentence, theorem~(W) gives the descent sentence,
and a true implication between the matrices, as a closure of the
first family, gives the termination sentence (\isn{idv\_AE\_mono});
so $\idvp{v}\bigl(\mathrm{TI}(T_k, F^{T_k,f_k}_0)\bigr)$ implies
$\idvp{v}(\forall x\,\exists y\ R_k(x,y))$ for all $v$ and $k$
(\isn{idv\_TI\_k\_B87}), likewise for the uniform order
(\isn{idu\_TI\_B87}) and for the relation of $\ltbh$ with the
level-$1$ sequence in canonical codes (\isn{idv\_TIbh\_B87}, with
\isn{idv\_Lbh\_rel} and \isn{idv\_bh\_desc}).  With the theorems of
the previous paragraph: the induction sentence along the order of
the level $v$ does not satisfy $\idvp{v}$
(\isn{idv\_not\_TI\_lv}), the one along the uniform order does not
satisfy $\idup$ (\isn{idu\_not\_TI\_U}), and the one along the
relation of $\ltbh$ does not satisfy $\idvp{v}$ for $v \le 1$
(\isn{idv\_not\_TIbh1}).  The last bound on $v$ is forced by the
argument: the termination sentence of level~$1$ is shown not
derivable at the level $1$, derivability passes upward in the level
(\isn{idv\_prv\_mono}), and so non-derivability passes downward
only.  Whether the termination sentence of level~$1$, or the
induction sentence along the relation of $\ltbh$, satisfies
$\idvp{v}$ for some $v \ge 2$ is not addressed by any theorem of
the development.

\paragraph{Consistency and controls.}
\lab{hol} The atom of the empty relation with no arguments does not
satisfy $\idvp{v}$ (\isn{idv\_prv\_sent\_ctrl}): by 4.14 the atom
would have a derivation at cut degree $1$, and by 4.7 with the
empty list a set of sentences of $L(N)_+$ with such a derivation
has a true member.  One cut then gives that $\idvp{v}(A)$ and
$\idvp{v}(\neg A)$ hold for no sentence $A$
(\isn{idv\_prv\_consistent}).  The argument is classical and runs
through the infinitary system; unlike the level-$1$ development, it
uses no structure in which the axioms hold, and none is defined.
The calculus is sound for every interpretation of $N$,
$P^{\mathfrak A}$ and $P^{\mathfrak A}_<$ (\isn{idv\_pl1\_sound});
this is a fact about the calculus and not about the axioms.  The
sentence $\forall x\,\exists y\,(x = y)$ satisfies $\idvp{v}$
(\isn{idv\_prv\_ctrl}), and Theorem~4.0 applied to it holds with a
witness (\isn{idv\_thm40\_ctrl}).

\paragraph{Departures from the print.}
\lab{argued} That the mechanized statements are the source's, up to
the following departures, is established by reading the print
against the theories; it is not a theorem.
\begin{itemize}
\item \emph{The level is a natural number.}  The print's $u$, $v$
  ``denote numbers $\le
  \omega$''~\cite[p.~144]{buchholz87independence}.  This subsection formalizes nothing at $\omega$; the development at
$\omega$ is \S\ref{app:cmp-idw}, and no theory $\mathrm{ID}_\omega$ is
formalized.
\item \emph{The relation symbols.}  The language has a symbol for
  every relation on the numbers, and (Ax1) covers the true literals
  over all of them, where the print has ``constants for primitive
  recursive predicates''~\cite[p.~143]{buchholz87independence}.
\item \emph{The arithmetic axioms.}  The family of true universal
  closures of quantifier-free formulas stands in the place of the
  axioms of Peano Arithmetic other than induction, which the print
  names and does not list.  It contains them, and more; totality of
  the primitive recursive functions is derived, not assumed.
\item \emph{Parameters and equality.}  The schemes are taken at
  formulas with parameters, and the axiom set has an equality family
  for the predicates $P^{\mathfrak A}$ and $P^{\mathfrak A}_<$.
\item \emph{The rule $(P^{\mathfrak A}_u)$ and the axioms are
  restricted to well-formed operator forms}, the print's positive
  operator forms; the datatype has the predicate symbols at every
  form.
\item \emph{The levels are stacked}, with the stage lemma in the
  place of the print's single iterated definition.
\item \emph{Lemma~4.10 at $P^{\mathfrak A}_{<u} j n$ with $j < u$}
  is derived by two basic inferences from (Ax2); the print's ``by
  (Ax1) or (Ax2)'' does not cover this atom.
\item \emph{Lemma~4.12 and its Proposition} take the derivation at
  the level $u$ and have no hypothesis $a \in T_u$; the sets are
  required to be positive at $u$, and the sentence condition is the
  one that the rules carry.
\item \emph{Proposition~2} has an existential cut degree and a
  closing assignment that sends the variables outside the conclusion
  to $0$, because the calculus has the cut rule and unrestricted
  witnesses; the print's Tait calculus is cited, not listed.
\item \emph{Proposition~1} has one $k$ per axiom, found after the
  closure over the parameters; the orders $\tilde k + D_0 1$ of 4.11
  and $\tilde k + D_{u+1} 0$ of 4.13 are brought below
  $\widetilde{k+1}$ and beyond by 4.9.
\item \emph{Theorem~4.14} is stated in the form that its proof
  produces, with the order $D^{k+2}_v 0$ at the cut degree $k$ and
  one cut per axiom.
\item \emph{The Corollary's sentence} is proved not derivable in two
  forms, the plain sentence $\forall x\,\exists y\ R_v(x,y)$ and the
  shifted one, because the development's sequence at $n + 1$ is the
  print's at $n$; for the union of the levels the sentences range
  over the codes of pairs, or carry the level as a further
  universal quantifier.  \lab{argued} That the sequences are the
  print's $(D_0 D^n_v 0)[1][2]\cdots[k]$ with this offset rests on
  the ports of \S\ref{app:cmp-bound}.
\end{itemize}

\paragraph{The dependency check.}
A theory of the session inspects the proof terms at build time
(\isn{IDV\_Check}; the finitary session has its own,
\isn{IDV\_FCheck}).  It checks that no oracle lies under the
headline theorems; that every fact in the cones of \isn{idv\_thm40},
\isn{idv\_l414}, \isn{idv\_l414\_1}, \isn{idv\_prop1} and
\isn{idv\_prop2\_sent} belongs to a theory of an allow-list (the two
sessions, the theories of the terms, of the source's section~3 and
of the ports of $H$ and $c^n_v$) and that none has a name of the
level-$1$ derivability relations, of the non-termination facts or of
a host; that the cones of the non-derivability headlines contain the
expected facts (Theorem~4.0, the bridges, the bound theorems) and no
level-$1$ theorem; and that each test fails on a wrong expectation.
It also compares the bound term $H_{D_0 D^n_1 0}(1)$ in the
statement of \isn{idv\_thm40} at $v = 1$ with the bound term of the
level-$1$ theorem \isn{id1\_thm40}: the two terms are the same.
The comparison is of the bound term and of nothing else; the two
theorems are about different predicates over different languages.

\paragraph{What this subsection does not state.}
No theorem relates $\idvp{v}$ to a theory $\mathrm{ID}_v$, and none
relates $\idvp{1}$ to the predicate $\idprv$ of
\S\ref{app:cmp-id1}; the containment of a transcription of
$\mathrm{ID}_v$ in the axiom set is argued in \S\ref{sec:compare}.
No structure is defined in which the axioms with stages hold.
This subsection formalizes nothing at $\omega$ (see
\S\ref{app:cmp-idw}), and nothing of the source's passage from the theories $\mathrm{ID}_v$ to subsystems of analysis.
For the relation of $\ltbh$ there is a theorem at the levels $0$ and
$1$ only.  No theorem states that a sentence shown not derivable is
true, and no theorem compares $\idvp{v}$ with a host.

\subsubsection{Section~4 of Buchholz 1987 at $\omega$}
\label{app:cmp-idw}

This subsection gives the proofs behind \cref{thm:b87} at $\omega$,
behind the paragraph ``The sentence at $\omega$'' of
\S\ref{app:cmp-prv}, and behind the theorems about
$\idwp$ in \S\ref{sec:cmp-wfq} on $\WF(\ltq)$.  The development carries out
section~4 of~\cite{buchholz87independence} at $v = \omega$ in three
sessions, \isn{IDW\_Gate} (sections~2 and~3 over the terms with the
label $\omega$ of \S\ref{app:cmp-bound}), \isn{IDW\_Fin} (the axiom set
and the predicate) and \isn{IDW\_Inf} (the infinitary system and the
theorems), over the language and the calculus of \S\ref{app:cmp-idv}.
Every result below is \lab{hol} unless it carries another label.  The
axiom set \isn{idw\_ax} has the families of the axiom set at a finite
level, with the fourth replaced by the source's $(P^{\mathfrak A}.2)$ of
$\mathrm{ID}_\omega$, the stage $y$ bound by a universal and the formula
$F$ free to mention it; $\idwp(A)$ holds when $A$ is a sentence of
$L_{\mathrm{ID}}$ that the calculus derives from finitely many of these
axioms (\isn{idw\_prv}).  Every axiom of every finite level satisfies
$\idwp$, the stage axioms through an instance step from the axiom at
$\omega$ at a formula in which $y$ is vacuous (\isn{idw\_prv\_of\_ax});
hence every sentence that satisfies some $\idvp{v}$, or $\idup$,
satisfies $\idwp$ (\isn{idw\_prv\_of\_idv}, \isn{idw\_prv\_of\_idu}).
The axiom at $\omega$ is an axiom of no finite level
(\isn{idw\_ax\_new\_ctrl}); this says nothing about whether $\idup$
derives it.  The infinitary system at $\omega$ has the rules
$\Omega_{u+1}$ for every $u$, with the finite levels as its lower
relations; at an order in $T_u$ it derives what the level $u$ derives
(\isn{idw\_cstage}).  Cut elimination 4.5 holds at every $\rho \le
\omega$ (\isn{idw\_l45}), collapsing 4.6 at every finite $v$
(\isn{idw\_l46}), the bound lemmas 4.7 and 4.8 at $\omega$
(\isn{idw\_l47}, \isn{idw\_l48\_omega}), and the embedding lemmas 4.9 to
4.13 at every stage $u$.  As in the source's conclusion (``By combining
the Theorems 4.14, 4.5, 4.8''~\cite[p.~153]{buchholz87independence}),
4.6 enters only inside 4.7 at finite levels, and no collapsing at
$\omega$ is used.  Proposition~1 holds for every axiom of \isn{idw\_ax}
(\isn{idw\_prop1w}); the new case, the source's case~4 (p.~152), applies
the rule $\forall^\infty$ over the stage, with 4.13 at each stage $u$
and the instance identity \isn{idw\_inst\_P2T}.  It takes another
ordinal route than the print: from $\tilde k + D_{u+1} 0$ with ``$u
\notin N$'' in the sequent to $\widetilde{k+1}$, where the print goes
through $\tilde k \cdot 2$ to $\widetilde{k+2}$; the bound is
existential, as in the print.  Theorem~4.14 and Theorem~4.0 hold at
$\omega$ for $\idwp$ (\isn{idw\_l414}, \isn{idw\_thm40}), with the bound
$H_{D_0 D^n_\omega 0}(1)$, the same term as in
\isn{rga.b87c\_not\_thm40W} (a build-time comparison).  $H$ is the port
of \S\ref{app:cmp-bound}, evaluated on every term of $T_0$ through a
domain theorem proved by transfinite induction over the terms
(\isn{idw\_H\_dom}), not through the validity-based domain lemma of that
port.  The termination sentence at $\omega$, plain and shifted, does not
satisfy $\idwp$ (\isn{idw\_not\_B87W}), nor $\idup$
(\isn{idw\_not\_B87W\_idu}).  The false atom does not satisfy $\idwp$,
$\idwp$ holds of no sentence together with its negation, and it holds of
$\forall x\,\exists y\,(x = y)$ (\isn{idw\_prv\_sent\_ctrl},
\isn{idw\_prv\_consistent}, \isn{idw\_prv\_ctrl}).  A build-time check
(\isn{IDW\_Check}) finds no oracle; it finds no derivability fact of a
finite level or of level~$1$ and no non-termination fact under the bound
theorem, and the validity-based facts of the port of $H$ absent.  At a
finite level the bound of the port at $\omega$ is the bound of
\S\ref{app:cmp-idv} (\isn{idw\_F4\_bound}), a cross-check outside the
cones of the headlines.

\emph{The descent and induction sentences along $\ltq$}
(theories \isn{IDW\_WDesc} and \isn{IDW\_Desc} of the session
\isn{IDW\_Inf}).  \lab{hol} As in \S\ref{sec:compare}, $\ltq$
stands here also for the relation symbol of the test of the order
(\isn{idw\_Rq}) and $s_q$ for the measured sequence of the host's
sentence at $\omega$ (\isn{idw\_Sq}); both are read in the paragraph
``The descent forms'' of \S\ref{app:cmp-bound}.  The descent
sentences are $\forall n\,\exists j\ N^{\ltq,s_q}(n,j)$ and its
shifted form (\isn{idw\_DescW}), and the induction sentence is
$\mathrm{TI}(\ltq, F^{\ltq,s_q}_0)$, with the formulas of
\S\ref{app:cmp-idv}.  Neither descent sentence along $\ltq$ over the
host's measured sequence satisfies $\idwp$ (\isn{idw\_not\_descW},
from \isn{idw\_Tsh\_bound} and \isn{rga.b87cw\_bound\_desc}, the plain
form through \isn{idw\_shift}).  The matrix $N^{\ltq,s_q}$ agrees at
every pair with the matrix of the termination sentence at $\omega$
(\isn{idw\_ND\_q\_iff}, through \isn{rga.b87cw\_nodesc\_iff}); so
this theorem is \isn{idw\_not\_B87W} read through the test of the
order, and not an independent result.  Theorem~(W) holds for $\idwp$
at every relation and every sequence (\isn{idw\_thmW}): the proof is
the derivation \isn{idv\_W\_pl1} of \S\ref{app:cmp-idv}, with the
totality sentences through \isn{idw\_prv\_of\_idv} and the closure as
an axiom of the first family (\isn{idw\_ax\_Q}).  By theorem~(W) and
the plain descent sentence, the induction sentence along $\ltq$ does
not satisfy $\idwp$ (\isn{idw\_not\_TI\_q}).  None of the three
sentences satisfies $\idup$ (\isn{idw\_not\_descW\_idu},
\isn{idw\_not\_TI\_q\_idu}).  Four controls accompany these
theorems.  The three sentences are closed sentences of
$L_{\mathrm{ID}}$ (\isn{idw\_TI\_q\_sent}), so no syntactic condition
of $\idwp$ fails at them.  At the empty relation the induction
sentence satisfies $\idwp$ at every formula of $L_{\mathrm{ID}}$ with
at most $x$ free (\isn{idw\_TI\_false}), in particular at the
formula $F_0$ for the empty relation over the same sequence $s_q$
(\isn{idw\_TI\_ctrl}), and theorem~(W) applies to that instance: the
plain descent sentence over $s_q$ at the empty relation satisfies
$\idwp$ (\isn{idw\_NDS\_ctrl}).  The bound of the test of $\ltq$ is
attained, and the test holds at the first step of every sequence
(\isn{rga.b87cw\_bound\_desc\_tight}, \isn{rga.b87cw\_desc\_live};
\S\ref{app:cmp-bound}).  The build-time check treats these theorems
in a separate block, whose lists are not those of the bound theorem:
the block finds no oracle under them and no named host or semantic
fact of the host at $\Tq$ under the headlines and the readings, and
pins the route of
\isn{idw\_not\_TI\_q}, whose cone contains \isn{idw\_thmW} and
\isn{idw\_not\_descW} and neither \isn{idw\_not\_B87W} nor
\isn{idw\_ND\_q\_iff}.

\lab{argued} That the axiom set contains a
transcription of the axioms of $\mathrm{ID}_\omega$, and that the
induction sentence reads $\WF(\ltq)$ at the formula
$F^{\ltq,s_q}_0$, is argued in
\S\ref{sec:compare}.  With parameters in the schemes, the reading in
which $F$ may mention $y$ and the reading in which it may not give the
same theorems.  Departures from the print beyond those of
\S\ref{app:cmp-idv}: the ordinal route of case~4 above; 4.6 at finite
$v$ only; 4.8 stated at every level.  Not stated: a theory
$\mathrm{ID}_\omega$, any passage to
$(\Pi^1_1\text{-}\mathrm{CA})+\mathrm{BI}$, and the truth of the
termination, descent and induction sentences.

\subsubsection{Section~4 of Buchholz 1987 at level~1: the earlier development}
\label{app:cmp-id1}

This subsection gives the proofs behind the paragraph ``The earlier
development at level~1'' of \S\ref{sec:cmp-term} and behind
\S\ref{app:cmp-id1-arg}.  It is kept beside
\S\ref{app:cmp-idv}, which covers every finite level, because the
two are separate developments: the one described here has a
stage-free language, two relations in the place of the stacked
levels, and a predicate $\idprv$ of its own.  The proofs of the
lemmas have the shape of those in \S\ref{app:cmp-idv}, which gives
the fuller account of the cases that occur at every level; this
subsection states the level-$1$ lemmas as they are in HOL.  The
development carries out section~4
of~\cite{buchholz87independence} at $v = 1$: the infinitary system,
its cut elimination and collapsing, the bound theorem, the embedding
of a finitary calculus with an axiom set, and Theorem~4.0 for the
derivability predicate $\idprv$ that the calculus and the axiom set
define.  Here $\cmpd{a}{m} \Gamma$ is the derivability relation of the
source's infinitary system, with an order $a$ and a cut degree $m$
(defined below); it is not a host of this paper.  The theories are those of the sessions \isn{ID1\_Gate},
\isn{ID1\_Sec3} and \isn{ID1\_Inf}; the names of this subsection that
begin with \isn{id1} are declared at the top level.  Every result
below is \lab{hol} unless it carries another label; statements about
the print are cited with its page.  No result below is a statement
about the theory $\mathrm{ID}_1$.  The terms $a, b, c, z$
are the OT terms of \S\ref{app:cmp-bound}, with the port of $a[z]$
(\isn{b87\_fs}) and of $H$ (\isn{b87c\_H}); $T_0$ and $T_1$ are the
ports of the source's sets of terms (\isn{ot\_T}), $a + b$ is the sum
of terms (\isn{id1g\_add}), a number $n$ stands for the term
$D_0 0 + \cdots + D_0 0$ with $n$ summands, and $D^m_1 0$ has $m + 1$
symbols $D_1$ (\isn{b87c\_D}), as in the source.  The relation
$c \ll_k a$ of the source's section~3 is the inductive predicate
\isn{id1g\_ll}, and $c \leqq_k a$ is ``$c = a$ or $c \ll_k a$''
(\isn{id1s\_le}).  The development proves the source's Lemmas~3.1
to~3.8 about these relations and about $H$ for the ports
(\isn{id1s\_l31a} to \isn{id1s\_l38b}); the proofs below cite them by
the source's numbers.

\paragraph{Syntax.}
The development writes bound variables as de~Bruijn indices; this
subsection writes names.  Terms (\isn{id1\_tm}) are built from
variables, $0$ and the successor symbol $'$; the closed terms are the
numerals.  Operator forms (\isn{id1\_op}) and formulas
(\isn{id1\_fm}) are in negation normal form, as in the source, which
follows Tait: ``the formulas are built up from atomic and negated
atomic formulas by means of $\wedge$, $\vee$, $\forall$
$\exists$''~\cite[p.~144]{buchholz87independence}, and $\neg A$
denotes the dual formula (\isn{id1\_neg}).  The atoms of a formula
are $R(t_1, \ldots, t_n)$ for a relation $R$ on the numbers, $N t$,
and $P^{\mathfrak A} t$ for an operator form $\mathfrak A$; the atoms
of an operator form are $R(t_1, \ldots, t_n)$ and $X t$.  An operator
form is \emph{well-formed} (\isn{id1\_opwf}) when $X$ does not occur
negated and at most the variable $x$ is free.  Four notions of the
source are defined by recursion on formulas.
\begin{itemize}
\item The \emph{length} $|A|$ (\isn{id1\_len}): $|N t| = |\neg N t| =
  0$; $|A| = 1$ for every other atom and negated atom;
  $|A \wedge B| = |A \vee B| = \max\{|A|, |B|\} + 1$;
  $|\forall x\,A| = |\exists x\,A| = |A| + 1$
  \cite[p.~144]{buchholz87independence}.  The \emph{cut degree} of a
  derivation bounds the lengths of its cut formulas: a cut at degree
  $m$ has a cut formula of length below $m$.
\item The \emph{relativization to $N$} (\isn{id1\_rN}): ``$A^N$
  denotes the result of restricting all quantifiers in $A$ to
  $N$''~\cite[p.~145]{buchholz87independence}; that is,
  $(\forall x\,A)^N$ is $\forall x\,(x \notin N \vee A^N)$ and
  $(\exists x\,A)^N$ is $\exists x\,(x \in N \wedge A^N)$, where
  $t \in N$ is $N t$ and $t \notin N$ is $\neg N t$.
\item The set $\mathrm{Pos}_0$ (\isn{id1\_pos0}): the formulas with
  no atom $\neg P^{\mathfrak A} t$.
\item The set $L(N)_+$ (\isn{id1\_LNp}): the formulas with no
  predicate $P^{\mathfrak A}$ and no atom $\neg N t$.
\end{itemize}
For an operator form $\mathfrak A$ and a formula $F(x)$,
$\mathfrak A(F, t)$ is $\mathfrak A$ with every $X s$ replaced by
$F(s)$ and $x$ by $t$, and $\mathfrak A^N(F, t)$ is the same with the
quantifiers of $\mathfrak A$ restricted to $N$ and $F$ left as it is
given.  A formula with no free variable is a \emph{sentence}
(\isn{id1\_sent}).  A sentence without $N$ and without predicates
$P^{\mathfrak A}$ is true or false in $\mathbb{N}$ (\isn{id1\_true}).

\paragraph{The infinitary system at level~1.}
The source defines one relation $\cmpd{a}{m} \Gamma$ (``$\Gamma$ is
derivable with order $a \in T$ and cutdegree
$m \in \mathbb{N}$''~\cite[p.~145]{buchholz87independence}) on finite
sets $\Gamma$ of sentences, by an iterated inductive definition: the
rule $\Omega_{u+1}$ has a premise for every derivation with an order
in $T_u$, and these derivations are defined
before~\cite[p.~146]{buchholz87independence}.  At $v = 1$ only
$\Omega_1$ occurs, and the development defines two inductive
predicates: the \emph{stage-$0$ relation} $\cmpdz{a}{m} \Gamma$
(\isn{id1i\_D0}), with the rules of \cref{fig:id1rules} except
$(\Omega_1)$, and the relation $\cmpd{a}{m} \Gamma$ (\isn{id1i\_D}),
with all of them, where the rule $(\Omega_1)$ reads the stage-$0$
relation in its second premise.  The \emph{Omega rule} is this rule
$(\Omega_1)$: it has one premise for each stage-$0$ derivation of
$P^{\mathfrak A} n$ within a set of positive sentences, and the order
of that premise is the fundamental-sequence term $a[z]$ at the order
$z$ of the derivation.  On orders in $T_0$ the two relations
coincide (\isn{id1i\_cstage}), so the two predicates are the two
stages of the source's definition.  The \emph{basic inferences} are
(\isn{id1i\_bas}):
\[
  A_0, A_1 \vdash A_0 \wedge A_1; \quad
  A \vdash A \vee B; \quad B \vdash A \vee B; \quad
  (A(n))_{n \in \mathbb{N}} \vdash \forall x\,A(x); \quad
  A(n) \vdash \exists x\,A(x); \quad
  n \in N \vdash n' \in N
\]
\cite[p.~145]{buchholz87independence}; the fourth, $(\forall^\infty)$,
has one premise for each numeral.  The side relation of the rule
$(\ll)$ is $c \ll_\Gamma a$, defined as $c \ll_k a$ with
$k := \max(\{2\} \cup \{3n : \neg N n \in \Gamma\})$
\cite[p.~145]{buchholz87independence} (\isn{id1i\_kG}).

\begin{figure}[H]
\small
\begin{tabular}{@{}p{0.11\linewidth}p{0.85\linewidth}@{}}
\toprule
(Ax1) & $\cmpd{a}{m} \Gamma, A$ if $A$ is a true sentence
  $R(t_1, \ldots, t_n)$ or $\neg R(t_1, \ldots, t_n)$, or $A$ is
  $0 \in N$\\
(Ax2) & $\cmpd{a}{m} \Gamma, \neg A, A$ if $A$ is $n \in N$ or
  $P^{\mathfrak A} n$\\
(Bas) & if $(A_i)_{i \in I} \vdash A$ is a basic inference with
  $A \in \Gamma$ and $\cmpd{a}{m} \Gamma, A_i$ for all $i \in I$, then
  $\cmpd{a+1}{m} \Gamma$\\
$(P^{\mathfrak A})$ & if $\cmpd{a}{m} \Gamma,\ n \in N \wedge
  \mathfrak A^N(P^{\mathfrak A}, n)$ and $P^{\mathfrak A} n \in \Gamma$,
  with $\mathfrak A$ well-formed, then $\cmpd{a+3}{m} \Gamma$\\
(Cut) & if $\cmpd{a}{m} \Gamma, \neg C$ and $\cmpd{a}{m} \Gamma, C$
  and $|C| < m$, then $\cmpd{a+1}{m} \Gamma$\\
$(\Omega_1)$ & if $\mathrm{dom}(a) = T_0$ and
  $\cmpd{a[1]}{m} \Gamma, P^{\mathfrak A} n$, and
  $\cmpd{a[z]}{m} \Delta, \Gamma$ for all $z \in T_0$ and all finite
  sets $\Delta$ of sentences in $\mathrm{Pos}_0$ with
  $\cmpdz{z}{1} \Delta, P^{\mathfrak A} n$, then
  $\cmpd{a}{m} \Gamma$\\
$(\ll)$ & if $\cmpd{b}{m} \Gamma$ and $b \ll_\Gamma a$, then
  $\cmpd{a}{m} \Gamma$\\
\bottomrule
\end{tabular}
\caption{The rules of the infinitary system at level~1
(\isn{id1i\_D}; without $(\Omega_1)$, and with $\cmpdz{}{}$
throughout, the stage-$0$ relation \isn{id1i\_D0}),
after~\cite[p.~146]{buchholz87independence}.  $\Gamma$ and $\Delta$
are finite sets of formulas, $\Gamma, A$ is $\Gamma \cup \{A\}$, the
cut formula $C$ is a sentence, and $n$ is a numeral.}
\label{fig:id1rules}
\end{figure}

\paragraph{Structural lemmas, cut elimination and collapsing.}
The statements of this paragraph are the source's 4.1 to~4.8 at
$v = 1$~\cite[pp.~145--149]{buchholz87independence}, for the two
relations of \cref{fig:id1rules}.

\medskip
\noindent\textbf{Lemmas~4.1 to~4.3} (\isn{id1i\_l41a},
\isn{id1i\_l41b}; \isn{id1i\_l42a}, \isn{id1i\_l42b},
\isn{id1i\_l42c}; \isn{id1i\_inv}, \isn{id1i\_l43\_and1},
\isn{id1i\_l43\_and2}, \isn{id1i\_l43\_all}).
\lab{hol}
\emph{The relation $\ll_\Gamma$ is kept when $\Gamma$ grows, and it
is the same with and without $0 \notin N$ in $\Gamma$.  If $\cmpd{a}{m} \Gamma$, then
$\cmpd{a}{k} \Delta$ for $m \le k$ and $\Gamma \subseteq \Delta$, and
$\cmpd{c+a}{m} \Gamma$; and $\cmpd{a}{m} \Gamma, 0 \notin N$ gives
$\cmpd{a}{m} \Gamma$.  Inversion: $\cmpd{a}{m} \Gamma, A_0 \wedge A_1$
gives $\cmpd{a}{m} \Gamma, A_i$, and
$\cmpd{a}{m} \Gamma, \forall x\,A(x)$ gives $\cmpd{a}{m} \Gamma, A(n)$
for every $n$.}

\pfsketch
Lemma~4.1(a) is Lemma~3.4(a) with the monotonicity of $k$ in
$\Gamma$, and 4.1(b) holds because $0 \notin N$ adds $0$ to the set
whose maximum is $k$; 4.2 and 4.3 are inductions on the derivation
(the source: transfinite induction on the order).  The
development proves inversion once, for a compound formula and any
set that meets the premises of every basic inference with that
conclusion (\isn{id1i\_inv}), and reads off the three cases.

\medskip
\noindent\textbf{Lemma~4.4, reduction} (\isn{id1i\_l44}).
\lab{hol}
\emph{Let $C$ be a sentence with $|C| \le m$ of one of the shapes
$A \vee B$, $\exists x\,A(x)$, $\neg P^{\mathfrak A} t$, or a false
sentence $R(\ldots)$ or $\neg R(\ldots)$.  If
$\cmpd{a}{m} \Gamma_0, \neg C$ and $\cmpd{b}{m} \Gamma, C$, then
$\cmpd{a+b}{m} \Gamma_0, \Gamma$.}

\pfsketch
Induction on the second derivation.  Where its last inference is a
basic inference with conclusion $C$, inversion of the first
derivation at $\neg C$ gives the premise for a cut on a shorter
formula.

\medskip
\noindent\textbf{Theorem~4.5, cut elimination} (\isn{id1i\_l45}).
\lab{hol}
\emph{If $\cmpd{a}{m+1} \Gamma$ with $a \in T_1$ and $m > 0$, then
$\cmpd{D_1 a}{m} \Gamma$.}

\pfsketch
Induction on the derivation.  A cut on a formula of length $m$ is
replaced by the reduction lemma, applied to the cut formula or to its
dual, whichever has one of the four shapes; the other cases pass the
induction hypothesis through the same rule and adjust the order by
$(\ll)$ and Lemmas~3.1, 3.2, 3.4 and~3.5.  At the rule $(\Omega_1)$ the order
$D_1 a$ again has domain $T_0$, with $(D_1 a)[z] = D_1 (a[z])$.

\medskip
\noindent\textbf{Theorem~4.6, collapsing} (\isn{id1i\_l46}).
\lab{hol}
\emph{If $\cmpd{a}{1} \Gamma$ and $\Gamma$ consists of sentences in
$\mathrm{Pos}_0$, then $\cmpd{D_0 a}{1} \Gamma$.}

\pfsketch
Induction on the derivation.  At $(\Omega_1)$ the first premise
$\cmpd{a[1]}{1} \Gamma, P^{\mathfrak A} n$ is a set of positive
sentences, so the induction hypothesis gives a derivation of it with
the order $z := D_0 (a[1]) \in T_0$, which is a stage-$0$ derivation
(\isn{id1i\_cstage}).  The second premise at this $z$ and
$\Delta := \Gamma$ gives $\cmpd{a[z]}{1} \Gamma$, the induction
hypothesis applies again, and $D_0 (a[z]) \ll_\Gamma D_0 a$.  The
result has an order in $T_0$: no Omega rule is left.

\medskip
\noindent\textbf{Lemma~4.7 and Theorem~4.8, the bound}
(\isn{id1i\_l47}, \isn{id1i\_l48}).
\lab{hol}
\emph{Write $\models \Gamma(k)$ when some member of $\Gamma$ is true
in $\mathbb{N}$ with $N$ read as $\{i : 3i < k\}$.  If
$\cmpd{a}{1} i_1 \notin N, \ldots, i_r \notin N, \Gamma$ with $\Gamma$
a set of sentences in $L(N)_+$ and
$n \ge \max\{2, 3 i_1, \ldots, 3 i_r\}$, then
$\models \Gamma(H_{D_0 a}(n))$.  Consequently, if
$\cmpd{D^m_1 0}{1} (\forall x\,\exists y\,\varphi(x,y))^N$ with
$m \neq 0$ and $\varphi$ a $\Sigma_1$ formula with only $x$ and $y$
free, then for every
$n \ge m + 2$ some $k < H_{D_0 D^n_1 0}(1)$ has $\varphi(n,k)$ true in
$\mathbb{N}$.}

\pfsketch
The lemma is an induction on the derivation, following the cases
of~\cite[pp.~148--149]{buchholz87independence} (the source inducts on
the order): the function $H$
grows along $(\ll)$ and along the successor steps of the rules
(Lemmas~3.1, 3.2, 3.4 and~3.6), a cut on $i_0 \in N$ is split by comparing $3 i_0$ with
the bound reached so far, and the Omega rule is removed by collapsing
(\isn{id1i\_l46}) before the induction hypothesis is used.  The
development states the induction for an arbitrary split of the
derived set into the atoms $i \notin N$ and the rest
(\isn{id1i\_l47\_gen}).  For the theorem, inversion gives
$\cmpd{a}{1} n \notin N, (\exists y\,\varphi(n,y))^N$ with
$a := D^m_1 0$, the lemma gives a witness below $H_{D_0 a}(3n+2)$,
and Lemma~3.8 gives $H_{D_0 a}(3n+2) < H_{D_0 D^n_1 0}(1)$ for
$n \ge m + 2$.  A $\Sigma_1$ formula here is built from atoms
$R(\ldots)$ and $\neg R(\ldots)$ by $\wedge$, $\vee$ and $\exists$
(\isn{id1\_sig1}); for such a formula the truth of the relativized
form under any reading of $N$ implies its truth in $\mathbb{N}$.

\paragraph{The embedding lemmas.}
The source abbreviates $\tilde k := D^{k+2}_v 0$ and writes
$a \to_n b$ when a chain $a = a_0, \ldots, a_n = b$ has
$a_i + 1 \leqq_2 a_{i+1}$ for all
$i < n$~\cite[p.~149]{buchholz87independence}; at $v = 1$ these are
\isn{id1i\_kb} and \isn{id1i\_arr}.  If $a \to_n b$, then $n$
successive inferences that each raise the order by one lead from the
order $a$ to the order $b$.

\medskip
\noindent\textbf{Lemmas~4.9 to~4.11} (\isn{id1i\_l49a},
\isn{id1i\_l49b}; \isn{id1i\_l410}; \isn{id1i\_l411}).
\lab{hol}
\emph{$\tilde k \ll_1 \widetilde{k+1}$ and
$\tilde k \to_6 \widetilde{k+1}$.  Excluded middle: for every
sentence $A$, $\cmpd{\tilde k}{0} \neg A, A$ with $k := |A|$.  Number
induction in $N$: for every formula $F(x)$ with only $x$ free and
every $n$,
\[
  \cmpd{\tilde k + D_0 1}{0}\ \neg F(0),\
     \neg \forall x \in N\,(F(x) \to F(x')),\ n \notin N,\ F(n)
  \qquad (k := |F|).
\]}

\pfsketch
The ordinal facts come from Lemmas~3.5 and~3.7.  Excluded middle is
an induction on $|A|$: atoms by (Ax1) and (Ax2), and each connective
by its basic inferences and the facts of~4.9.  Number induction is
first proved with the order $\tilde k + 3n$, by induction on $n$,
from excluded middle at $F(n')$, $n$ applications of the inference
$(N)$, and the inferences $(\wedge)$ and $(\exists)$
(\isn{id1i\_l411\_1}); the term $\tilde k + 3n$ lies below
$\tilde k + D_0 1$ in the relation $\ll_{3n}$, and the atom
$n \notin N$ in the derived set is what makes the rule $(\ll)$
applicable with this index.

\medskip
\noindent\textbf{Lemma~4.12} (\isn{id1i\_l412}; its Proposition:
\isn{id1i\_l412\_gen}).
\lab{hol}
\emph{Let $F(x)$ have only $x$ free, $k := |F|$, and
$G :\equiv \forall x \in N\,(\mathfrak A^N(F,x) \to F(x))$.  If
$a \in T_0$, $\Delta \subseteq \mathrm{Pos}_0$ and
$\cmpd{a}{1} \Delta, P^{\mathfrak A} n$, then
$\cmpd{\tilde k + a}{1} \Delta, \neg G, F(n)$.}

\pfsketch
For a formula $A$ let $A^*$ be $A$ with every atom
$P^{\mathfrak A} t$ replaced by $F(t)$ (\isn{id1\_star}).  The
Proposition says: if $\cmpdz{a}{1} \Gamma_0, \Gamma$ with all members
in $\mathrm{Pos}_0$, then
$\cmpd{\tilde k + a}{1} \Gamma_0, \neg G, \Gamma^*$.  It is proved by
induction on the stage-$0$ derivation.  The rule
$(P^{\mathfrak A})$ with principal formula in $\Gamma$ is the case
that uses $\neg G$: its premise becomes
$n \in N \wedge \mathfrak A^N(F, n)$, excluded middle supplies
$\neg F(n), F(n)$, and the inferences $(\wedge)$ and $(\exists)$
derive $\neg G$, which is
$\exists x\,(x \in N \wedge \mathfrak A^N(F,x) \wedge \neg F(x))$.
The lemma is the Proposition at $\Gamma := \{P^{\mathfrak A} n\}$,
with \isn{id1i\_cstage} to pass from the relation to the stage-$0$
relation.  The relativization is what makes the instance fit:
the premise of $(P^{\mathfrak A})$ carries the conjunct $n \in N$
that the bounded quantifier of $\neg G$ asks for.

\medskip
\noindent\textbf{Lemma~4.13} (\isn{id1i\_l413}).
\lab{hol}
\emph{With $F$, $k$ and $G$ as in~4.12 and every $n$:
$\cmpd{\tilde k + D_1 0}{1} \neg G, \neg P^{\mathfrak A} n, F(n)$.}

\pfsketch
The proof is the source's~\cite[p.~151]{buchholz87independence}: let
$b := \tilde k + D_1 0$; then $\mathrm{dom}(b) = T_0$ and
$b[z] = \tilde k + z$ (\isn{id1i\_Om\_dom}, \isn{id1i\_Om\_fs}).  The
second premise of the Omega rule at $z$ and $\Delta$ is Lemma~4.12,
weakened by $\neg P^{\mathfrak A} n$; the first premise holds by
(Ax2).  This is the only use of the Omega rule in the embedding: it
turns the stage-$0$ derivations of $P^{\mathfrak A} n$ into the
induction principle for $P^{\mathfrak A}$.

\paragraph{The finitary calculus and the axiom set.}
A \emph{Tait calculus} derives finite sets of formulas in negation
normal form, read as disjunctions.  The development's calculus
(\isn{id1\_pl1}) derives a set $\Gamma$ at a number $d$ of
eigenvariables: $\Gamma$ is derivable if it contains $A$ and $\neg A$
for some formula $A$; if it contains $A \wedge B$ and both
$\Gamma, A$ and $\Gamma, B$ are derivable; if it contains $A \vee B$
and $\Gamma, A$ or $\Gamma, B$ is derivable; if it contains
$\forall x\,A(x)$ and $\Gamma, A(y)$ is derivable at $d + 1$ with
$y$ the new eigenvariable; if it contains $\exists x\,A(x)$ and
$\Gamma, A(t)$ is derivable for a term $t$ whose variables are among
the $d$ eigenvariables (\isn{id1\_tcl}); and, by the cut rule, if
$\Gamma, C$ and $\Gamma, \neg C$ are derivable, for any formula $C$.
The axiom set (\isn{id1\_ax}) and the predicate $\idprv$
(\isn{id1\_prv}) are those of \S\ref{app:cmp-id1-arg}: $\idprv(A)$ holds
when $A$ is a sentence and the calculus derives, at $d = 0$, the set
$\{A, \neg A_1, \ldots, \neg A_r\}$ for some axioms
$A_1, \ldots, A_r$.

\medskip
\noindent\textbf{Proposition~1, the axioms} (\isn{id1i\_prop1}).
\lab{hol}
\emph{For every axiom $B$: $\cmpd{\tilde k}{1} B^N$ with
$k := |B^N| + 4$.}

\pfsketch
Induction on the definition of the axiom set, with one lemma for
each kind of axiom.  A true quantifier-free sentence built from
relation atoms: by (Ax1) and the inferences $(\wedge)$, $(\vee)$
(\isn{id1i\_ax\_qfR}).  Induction at $F$: Lemma~4.11 at $F^N$
(\isn{id1i\_ax\_ind}).  The closure axiom
$\forall x\,(\neg\mathfrak A(P^{\mathfrak A}, x) \vee
P^{\mathfrak A} x)$: from (Ax2), excluded middle, $(\wedge)$ and the
rule $(P^{\mathfrak A})$ (\isn{id1i\_ax\_p1}).  The induction axiom
for $P^{\mathfrak A}$ at $F$: Lemma~4.13 at $F^N$, the one case at
cut degree~$1$ (\isn{id1i\_ax\_p2}).  The Leibniz axiom: at numerals
$i$, $j$ either $i \neq j$ is true, or (Ax2) applies
(\isn{id1i\_ax\_leib}).  The closure clause of the axiom set, from
all numeral instances $C(n)$ to $\forall x\,C(x)$: by the induction
hypothesis at every $n$, then $(\vee)$ with $n \notin N$ and
$(\forall^\infty)$.

\medskip
\noindent\textbf{Proposition~2, the calculus} (\isn{id1i\_prop2};
for sentences \isn{id1i\_prop2\_0}).
\lab{hol}
\emph{If the calculus derives a set $\Gamma$ of sentences at $d = 0$,
then there are $k$ and $M$ with $\cmpd{\tilde k}{M} \Gamma^N$.  In
general, if it derives $\Gamma$ at $d$ eigenvariables, there are $k$
and $M$ such that for all numerals $i_1, \ldots, i_d$:
$\cmpd{\tilde k}{M} i_1 \notin N, \ldots, i_d \notin N,
\Gamma(i_1, \ldots, i_d)^N$.}

\pfsketch
Induction on the derivation in the calculus, uniformly in the
numerals substituted for the eigenvariables.  The axiom case is
excluded middle (4.10).  The universal rule is $(\vee)$ and
$(\forall^\infty)$ over the instances of the eigenvariable.  At the
existential rule the witness $t(i_1, \ldots, i_d)$ is a numeral,
$t \in N$ is derived from the atoms $i_j \notin N$ by (Ax2) and the
inference $(N)$, and $(\wedge)$, $(\exists)$ conclude.  The cut rule
of the calculus becomes a (Cut) of the infinitary system, at a degree
above the length of the cut formula; this is why the cut degree $M$
is existential.

\medskip
\noindent\textbf{Theorem~4.14} (\isn{id1i\_l414},
\isn{id1i\_l414\_1}).
\lab{hol}
\emph{If $\idprv(A)$, then there is $k$ with
$\cmpd{\tilde k}{k} A^N$; and there is $j \neq 0$ with
$\cmpd{D^j_1 0}{1} A^N$.}

\pfsketch
Proposition~2 gives
$\cmpd{\tilde k}{M} A^N, \neg A_1^N, \ldots, \neg A_r^N$, and
Proposition~1 gives a derivation of each $A_i^N$.  One cut for each
axiom removes the $\neg A_i^N$ (\isn{id1i\_cuts}), at a degree above
the lengths of all the $A_i^N$.  The second form follows by iterating
cut elimination (\isn{id1i\_l45\_it}) down to degree~$1$: each
application of 4.5 puts one more $D_1$ in front of the order.

\medskip
\noindent\textbf{Theorem~4.0 at $v = 1$} (\isn{id1\_thm40}).
\lab{hol}
\emph{If $\idprv(\forall x\,\exists y\,\varphi(x,y))$ with $\varphi$ a
$\Sigma_1$ formula, then there is $p$ such that for every $n \ge p$
some $k < H_{D_0 D^n_1 0}(1)$ has $\varphi(n,k)$ true in
$\mathbb{N}$.}

\pfsketch
As in the source: ``By combining the Theorems 4.14, 4.5, 4.8 we
obtain Theorem~4.0 \ldots''~\cite[p.~153]{buchholz87independence}.  Here
4.14 in its second form gives
$\cmpd{D^j_1 0}{1} (\forall x\,\exists y\,\varphi)^N$ with
$j \neq 0$, and 4.8 concludes with $p := j + 2$.

\medskip
\noindent\textbf{The termination sentence} (\isn{id1\_B87\_shift},
\isn{id1\_not\_B87}).
\lab{hol}
\emph{Let $R_1$ be the relation $f_1(n,j) = 0$ (\isn{id1\_RB87}),
$S$ the sentence $\forall x\,\exists y\,R_1(x,y)$ (\isn{id1\_B87S})
and $\hat S$ the sentence
$\forall x\,\exists j\,\exists m\,(m' = j \wedge R_1(x', m))$
(\isn{id1\_B87T}).  If $\idprv(S)$ then $\idprv(\hat S)$.  Neither
$\idprv(S)$ nor $\idprv(\hat S)$ holds.}

\pfsketch
The first statement is a derivation in the calculus
(\isn{id1\_B87\_shift\_pl1}): instantiate $S$ at the eigenvariable's
successor, and from a witness $m$ take $j := m'$; the conjunct
$m' = m'$ comes from the axiom $\forall x\,(x = x)$, which is in the
axiom set as a true universal closure (\isn{id1\_ax\_Refl}), and
derivability passes along the derivation by cuts
(\isn{id1\_prv\_mp}).  If $\idprv(\hat S)$, Theorem~4.0 at the matrix
$\exists m\,(m' = j \wedge R_1(n', m))$ gives a $p$ such that every
$n \ge p$ has a $j < H_{D_0 D^n_1 0}(1)$ and an $m$ with $m + 1 = j$
and $f_1(n+1, m) = 0$.  This contradicts
\isn{rga.b87c\_not\_thm40} at $k = 1$ (\S\ref{app:cmp-bound}).

\medskip
\noindent\textbf{Soundness, consistency and controls}
(\isn{id1\_pl1\_sound}; \isn{id1\_prv\_consistent},
\isn{id1\_prv\_sent\_ctrl}, \isn{id1\_prv\_ctrl}).
\lab{hol}
\emph{If the calculus derives $\Gamma$, then under every
interpretation of $N$ and of the predicates $P^{\mathfrak A}$ by sets
of numbers and every assignment of numbers to the variables, some
member of $\Gamma$ is true.  For no sentence $A$ do both $\idprv(A)$
and $\idprv(\neg A)$ hold.  The atom of the empty relation with no
arguments, a false sentence, is not derivable, and
$\idprv(\forall x\,\exists y\,(x = y))$ holds.}

\pfsketch
Soundness is an induction on the derivation.  The underivable atom
does not go through a structure: if it were derivable, 4.14 in its
second form would give an infinitary derivation of it at an order
$a$ and degree~$1$, and Lemma~4.7 would make it true.  Consistency
follows by one cut.  The two controls show that the non-derivability
of $S$ is not an artifact of a predicate that derives nothing or
everything.

\paragraph{Departures from the print.}
The mechanized proof follows the source's section~4 lemma by lemma.
It departs from the print in the following places, each recorded in
the header of the theory concerned.
\begin{itemize}
\item \emph{Level~1 and stage~0 only.}  The development fixes
  $v = 1$.  Its language has the predicates of the source at
  stage~$0$ only, written without the stage argument, and operator
  forms without the variables $Y$ and $y$.  The source's rules
  $(P^{\mathfrak A}_{<u})$ and $(\neg P^{\mathfrak A}_{<u})$, the third
  alternative of (Ax1), the rules $\Omega_{u+1}$ with $u > 0$,
  clause~3 of the definition of length, case~1 ($u < v$) of the
  proof of~4.6, case~3 of the proof of the
  Proposition of~4.12 and cases~4 and~6 of the proof of Proposition~1
  have no instance and are not formalized.  Theorem~4.6 is stated at
  $\mathrm{Pos}_0$, and 4.5 at $T_1$.
\item \emph{The relation symbols.}  The source's language $L$ has
  ``constants for primitive recursive
  predicates''~\cite[p.~143]{buchholz87independence}; the
  development's has a symbol for every relation on the numbers.  A
  $\Sigma_1$ formula in \isn{id1\_thm40} is built from such atoms
  without bounded quantifiers.
\item \emph{The axioms.}  In the place of the axioms of Peano
  Arithmetic other than induction, of which the print says ``For any
  other axiom of PA the assertion is
  trivial''~\cite[p.~152]{buchholz87independence}, the axiom set has
  every true quantifier-free sentence built from relation atoms, and
  its closure clause replaces the universal closure of an axiom.
\item \emph{The bound of Proposition~1.}  The development proves the
  uniform index $|B^N| + 4$ at cut degree~$1$ for every axiom.  The
  print treats each axiom with its own index and uses the relation
  $\tilde k \cdot 2 \to_9 \widetilde{k+2}$, which the development
  proves (\isn{id1i\_arr9}) and does not use.
\item \emph{The calculus and Proposition~2.}  The print's PL1 is
  ``Tait's calculus for first-order predicate logic in the language
  $L_{\mathrm{ID}}$''~\cite[p.~152]{buchholz87independence}, and its
  Proposition~2 concludes at cut degree~$0$.  The development's
  calculus has the cut rule, so its Proposition~2 holds at some cut
  degree $M$, which 4.14 absorbs.  The witness of the existential
  rule is a term over the eigenvariables of the derivation; at
  $d = 0$ it is a numeral.  \lab{argued} For a derivable set of
  sentences this restriction loses nothing: in a derivation of such a
  set, every free variable that is not the eigenvariable of a
  universal inference below it can be replaced by $0$ beforehand.
  The print obtains the atom $k_0 \in N$ for the numeral of a witness
  from $k \ge k_0$; the development derives it by $k_0$ inferences
  $(N)$, from (Ax1) or, for a witness over an eigenvariable, from the
  atom $i \notin N$ by (Ax2) (\isn{id1i\_numN\_kb},
  \isn{id1i\_numN\_v}).
\item \emph{The cuts of 4.14.}  The print cuts once, with the
  relativized conjunction of the axioms used; the development cuts
  axiom by axiom.  The print's statement of 4.14 has the order
  $D^k_v 0$ and its proof the order $\tilde k$; \isn{id1i\_l414} is
  the proof's form.
\item \emph{Substitution and relativization.}  The print's proof of
  4.12 replaces $P^{\mathfrak A}$ by $F$ in formulas that are already
  relativized.  For a formula $C$, the law
  $(C^N)^* = (C^*)^N$ holds when $F$ is quantifier-free
  (\isn{id1\_star\_N}) and fails in general: for
  $F :\equiv \forall x\,R$ with a $0$-ary relation $R$ and
  $C :\equiv P^{\mathfrak A} 0$ the left side is $F$ and the right
  side is $F^N$ (\isn{id1\_star\_N\_cex}).  No headline uses this
  law.  The development states the Proposition of~4.12 with
  $\mathfrak A^N(F, x)$ as defined above, $F$ left as given, proves
  it without the hypotheses $a \in T_0$ and ``sentence'', and applies
  4.11 and 4.13 at the relativized $F^N$, as the print's proof of
  Proposition~1 does; the law it uses there relativizes $F$ as well,
  $(C^*)^N$ being $C^N$ with $P^{\mathfrak A}$ replaced by $F^N$
  (\isn{id1\_rN\_star}).
\item \emph{A lemma number.}  In case~2 of the proof of~4.5 the
  development uses Lemma~3.5(b) where the print names 3.5(a).
\item \emph{The shift.}  The step from $S$ to $\hat S$ uses the
  reflexivity axiom; the print's proof of the Corollary makes the
  corresponding step without comment.
\end{itemize}

\paragraph{The dependency check.}
A theory of the session (\isn{ID1I\_Check}) fails the build unless:
no headline depends on an oracle; \isn{id1\_not\_B87} depends on
\isn{rga.b87c\_not\_thm40}, on \isn{id1\_thm40}, on both
Propositions, on 4.5, on 4.8 and on the shift, and \isn{id1\_thm40}
does not depend on \isn{rga.b87c\_not\_thm40}; the proofs of
\isn{id1\_thm40} and of the two Propositions use facts of an explicit
list of theories only, among them no fact about the derivability or
the soundness of the paper's hosts or of \rga; and \isn{id1\_star\_N}
is used by no headline.  So the proof of Theorem~4.0 at $v = 1$ uses no fact about the hosts,
and only the last step of the headline, the refutation of the bound,
reads the development's sequence $f_1$.

\paragraph{What this subsection does not state.}
No statement above is about $\mathrm{ID}_1$ or any classical theory.
That every theorem of $\mathrm{ID}_1$ in the language $L$ satisfies
$\idprv$, by the translation of \S\ref{app:cmp-id1-arg}, is
\lab{argued} there and is not formalized: the development has no
datatype for the source's language with stages.  The truth of the
sentence $S$ in $\mathbb{N}$ is no theorem of this subsection.
This development formalizes nothing of the source's section~4 at an
index other than $1$; the development of \S\ref{app:cmp-idv} covers every finite index, and that of \S\ref{app:cmp-idw} the index
$\omega$.

\subsubsection{The classical readings in HOL}
\label{app:cmp-read}

For a closed term $R$ of \rga, $\cmpxtr R$ and $\cmpxnr R$ are the
true relation and the not-refuted relation of $R$ in the least
omega-model (\S\ref{app:four-neg}; \isn{rga.accRelO},
\isn{rga.accRelN}).

\medskip
\noindent\textbf{The reading of $\WF(\ltv)$}
(\isn{rga.sgv\_T1\_wf\_vOp}).
\lab{hol}
\emph{The relation $\cmpxnr{\ltv}$ is well-founded.}

\pfsketch
Three facts are composed.  The host at $\Tv$ derives $\WF(\ltv)$
(\cref{thm:veblen}, part~1).  The host at a table over a valued
order package is sound, and a sentence of the base language that such
a host derives from no hypothesis is true in the least omega-model
(\isn{sri\_sound.sri\_base\_omega\_true}); $\Tv$ is a table over the
numeral package, which is valued.  And for a closed $R$, if $\WF(R)$
is true in the least omega-model, then $\cmpxnr R$ is well-founded
(\isn{rga.sgv\_omv\_trmWF\_natD\_wf}): the \iga development identifies
the truth of an accessibility atom in that model with membership in
the accessible part of $\cmpxnr R$, and a relation all of whose points
are accessible is well-founded.  The relation $\cmpxnr{\ltv}$ is the
relation ``of the pairs of numbers at which the comparison term is
not false in the omega-model'' of \S\ref{sec:compare}.

\medskip
\noindent\textbf{The reading of accessibility along $\ltq$}
(\isn{rga.sgq\_wf}).
\lab{hol}
\emph{The reading of the comparison of the own-terms package is a
well-founded relation on the numbers.}

\pfsketch
The host at $\Tq$ derives $\forall x.\,\Acc_{\ltq}(x)$
(\cref{thm:four}, part~4), and the own-terms package is valued
(\isn{rga.sgq\_ordv}).  At a host over a valued package, soundness
reads each instance of the accessibility sentence at a numeral as
membership of the number in the accessible part of the reading of
the package's comparison (\isn{sgf\_hostv.sgq\_wf\_of\_acc\_all}), and
the relation is well-founded because every number is accessible.
Unlike the reading of $\WF(\ltv)$, this reading goes through the
certificate evaluation and the reading $\prec$ of the package, not
through the omega-model.

\smallskip
The ``second proof'' of \S\ref{sec:compare} is the theorem
\isn{otq\_wf\_cnt}.  \lab{hol} It says that the comparison of the
own-terms system, restricted to the valid countable terms of that
system, is a well-founded relation on \emph{terms}; its proof is a
direct argument in HOL in a session that loads no host.  The reading
of the package is a relation on numbers that codes this relation on
terms (the development states the term form of \isn{rga.sgq\_wf} as
\isn{rga.sgq\_wf\_terms}).  The two proofs thus establish the same
fact up to the coding of terms.  Their proofs are not transcribed.

\subsubsection{The bridge theorems}
\label{app:cmp-bridge}

A bridge theorem relates an order of the development to a HOL port
of a definition in a cited source.  All bridge theorems are theorems
of HOL, labeled \lab{hol}; all are pure HOL about terms of notation
systems, with the exceptions noted, which read a comparison term of
\rga through the least omega-model.  This sketch states the bridge
theorems and, for some, the shape of the proof; no bridge theorem
attaches an ordinal to a term.

\paragraph{The Veblen order and Pohlers' terms.}
Two theorems, as \S\ref{sec:compare} says.
\begin{enumerate}
\item \emph{The internal term on codes} (\isn{rga.veb\_denote}).  For
  terms $a$, $b$ of the development's Veblen notation, the pair of
  their codes lies in $\cmpxtr{\ltv}$ exactly when $a$ and $b$ are
  valid and $a < b$ in the comparison of the notation.  The proof
  computes the value of the comparison term in the least omega-model
  at numerals, where the term is decided, and reads the internal
  validity and comparison predicates at codes.
\item \emph{The notation and the textbook definition}
  (\isn{vpc\_tr\_bij}, \isn{vpc\_valid\_iff\_nf}, \isn{vpc\_lt\_tr}).
  Let $\tau$ be the translation that flattens $\varphi(a,b)+c$ into
  the list of its principal summands (\isn{vpc\_tr}).  A term $x$ is
  valid exactly when $\tau(x)$ is a term of the transcribed set
  $\mathrm{PC}_{\mathrm{NF}}(0)$ (\isn{vpc\_nf}); $\tau$ is a
  bijection from the valid terms onto that set; and for valid $x$,
  $y$, $x < y$ exactly when $\tau(x)$ lies below $\tau(y)$ in the
  transcribed comparison (\isn{vpc\_lt}).  These three statements are
  pure HOL.  The proof of the third is an induction on the sum of
  the sizes of $x$ and $y$ with a case analysis on the constructors,
  in which the comparison of two principal terms is the three clauses
  of the source (\isn{vpc\_phi\_cmp}); the cases are not described
  here.
\end{enumerate}
That the transcribed comparison is the order of the denoted ordinals,
and which ordinals the terms name, is cited in \S\ref{sec:compare}
and is not a theorem of the development.

\paragraph{The orders $\ltbh$, $\ltk k$, $\ltw$ and Buchholz's
terms.}
The development ports Buchholz's term system with the label
$\omega$ as a HOL type of terms with a validity predicate and a
comparison, and embeds the terms of the \iga development's system
with finite levels (the OT terms of \S\ref{app:four-neg}) into the
ported system by a map $e$ (\isn{otw\_emb}).  For a term $b$ of the
ported system, the \emph{segment below $b$} is the set of valid
terms below $b$.
\begin{enumerate}
\item \emph{The segments are images} (\isn{otw\_bridge\_k},
  \isn{otw\_bridge\_omega}).  Every valid term of the ported system
  below $D_0 D_{k+1} 0$ is $e(x)$ for a valid countable OT term $x$
  with levels at most $k$; every valid term below $D_0 D_\omega 0$ is
  $e(x)$ for a valid countable OT term $x$.  Pure HOL; the proofs
  are not described here.
\item \emph{The orders are pullbacks} (\isn{rga.otw\_row\_otk},
  \isn{rga.otw\_row\_omega}).  The true relation $\cmpxtr{\ltk k}$ is
  the inverse image, under the composition of the decoding of numbers
  into OT terms with $e$, of the comparison restricted to the segment
  below $D_0 D_{k+1} 0$, and that segment lies in the range of the
  composition.  The same holds of $\cmpxtr{\ltw}$ and the segment
  below $D_0 D_\omega 0$.  These two theorems read the comparison
  terms through the least omega-model; the reading is exact, since
  the terms are decided at numerals, and the true and the not-refuted
  relation coincide (\isn{rga.accRelN\_oOp\_eq}).  These theorems
  are the statement of \S\ref{sec:compare} that $\ltk k$ and $\ltw$
  are pullbacks of segments.
\item \emph{The segment below $D_0 D_{k+1} 0$ as a downward closure}
  (\isn{otw\_seg\_cnk}).  A valid term $y$ of the ported system lies
  below $D_0 D_{k+1} 0$ exactly when $y$ lies below $e(c^n_k)$ for
  some $n$, where the $c^n_k$ are a sequence of OT terms that the
  development defines for the level $k$ (\isn{otw\_cnk}).  These are
  the terms $c^n_k$ of~\cite[p.~204]{buchholz86new}, with $n$ symbols
  $D_k$; the term that~\cite{buchholz87independence} writes $c^n_k$
  has one symbol more and is the development's term at $n+1$
  (\isn{b87c\_c\_cnk}; \S\ref{app:cmp-bound}).  Pure HOL;
  the proof is not described here.  This theorem is the ``one further theorem of
  the development'' of the paragraph ``The same orders in the
  literature'' of \S\ref{app:cmp-wf}; the identification of the
  segment with a set of the source that the paragraph makes from it
  is labeled \lab{argued} there.
\item \emph{The level-$1$ system} (\isn{ot\_rd\_iso},
  \isn{rga.oOp\_bh\_bridge}).  The terms of the level-$1$ system
  behind $\ltbh$ are read into the OT terms by a map that preserves
  and reflects the comparison and validity and is onto the valid OT
  terms of level at most $1$.  At codes of terms of the level-$1$
  system, the second theorem compares true relations of order terms
  of the two systems: the full order term of the OT system and the
  order term of the OT system at level $1$ each have the same true
  pairs as the full order term of the level-$1$ system, and the
  countable order term of the OT system has the true pairs of that
  term between countable terms.  The second theorem does not mention
  the terms $\ltbh$ and $\ltk 1$ themselves; for these two terms the
  development states the readings of their true relations on codes
  separately (\isn{rga.accRelO\_bOpC}, \isn{rga.accRelO\_oOp}).  The
  sentence of \S\ref{app:cmp-wf} that $\ltbh$ is the case $k = 1$
  is thus a statement about the two orders on codes of terms of the
  level-$1$ system, obtained from these facts together.  The
  comparison terms $\ltbh$ and $\ltk 1$ are different terms of \rga.
\end{enumerate}

\paragraph{The own-terms order.}
No bridge theorem for $\ltq$ as a whole is stated:
\S\ref{sec:compare} names no notation system of the literature for
that order.  On the measured members of the host's sequence at
$\omega$ the test of $\ltq$ is read through the fixed embedding
(\isn{rga.b87cw\_lt\_read}; \S\ref{app:cmp-bound}).  The comparison
for $\WF(\ltq)$ uses the termination sentence of the third row of
the table in \S\ref{app:cmp-term} and the theorems of
\S\ref{app:cmp-idw} about $\idwp$.

\subsubsection{The interpretation of the accessibility calculus}
\label{app:cmp-interp}

This subsection gives the definitions behind \S\ref{sec:interp} and
sketches the proofs of \cref{thm:interp} and \cref{cor:interp}.  The
sessions are \isn{SIGA\_Interp\_Gate} (the code of an antecedent),
\isn{SIGA\_Interp} (the calculus, the translation and the theorem)
and \isn{SIGA\_Interp\_Adm} (the derived rules of the calculus, the
worked derivations and the corollary for decided matrices).  Every
statement below is
\lab{hol}; where its conclusion is a derivation in the host at $\Tu$,
the text says so.

\paragraph{Syntax.}
The development writes bound variables as de~Bruijn indices; this
subsection writes names.  The source terms and formulas are two
datatypes (\isn{sit\_tm}, \isn{sit\_fm}):
\begin{align*}
  s, t \;&::=\; x \;\mid\; 0 \;\mid\; S\,t \;\mid\; f(s,t) ,\\
  A, B \;&::=\; s = t \;\mid\; \bot \;\mid\; P_i(t) \;\mid\;
     A \wedge B \;\mid\; A \vee B \;\mid\; A \to B \;\mid\;
     \forall x.\,A \;\mid\; \exists x.\,A ,
\end{align*}
where $f$ ranges over the indices of the two-place primitive
recursive definitions and $i$ over the natural numbers.  A
specification is a list of pairs of formulas, and
\isn{sit\_spec\_ok}~$S$ says: for every $i$ below the length of $S$,
the free variables of $A_i$ are among $\{x\}$, those of $R_i$ among
$\{y, x\}$, and every predicate symbol in $A_i$ or $R_i$ has an
index below $i$.  A formula is a \emph{formula of the language of
$S$} (\isn{sit\_wf}) when its predicate symbols have indices below
the length of $S$.  The axioms $\mathrm{Clo}_i$ and
$\mathrm{Ind}_i(F)$ of \S\ref{sec:interp} are \isn{sit\_CloAx} and
\isn{sit\_IndAx}; in $\mathrm{Ind}_i(F)$ the formula $F$ has one
distinguished variable and may have further free variables.

\paragraph{The rules.}
The judgment $D; G \srcd{S} C$ is the inductive predicate
\isn{sit\_derives}.  \Cref{fig:srcrules} lists its rules.  In the
figure, ``$C$ ok'' abbreviates ``$C$ is a formula of the language of
$S$ with its free variables in $D$'', ``$A$ ok up to $x$'' allows
the formula $A$ the further free variable $x$, and a term in a rule
has its variables in $D$.

\begin{figure}[H]
\small
\begin{tabular}{@{}p{0.2\linewidth}p{0.76\linewidth}@{}}
\toprule
Hypothesis & $D; G \srcd{S} A$ for $A \in G$ (no side condition;
  \cref{thm:interp} asks that the members of $G$ be ok)\\
$\wedge$ & from $A$ and $B$ infer $A \wedge B$; from $A \wedge B$
  infer $A$, and infer $B$\\
$\vee$ & from $A$ infer $A \vee B$ and $B \vee A$, $B$ ok; from
  $A \vee B$, from $C$ under the hypothesis $A$ and from $C$ under
  the hypothesis $B$ infer $C$\\
$\to$ & from $B$ under the hypothesis $A$, $A$ ok, infer $A \to B$;
  from $A \to B$ and $A$ infer $B$\\
$\bot$ & from $\bot$ infer $C$, $C$ ok\\
$\forall$ & from $A(x)$ with $x$ a new declared variable that does
  not occur in $G$ infer $\forall x.\,A$; from $\forall x.\,A$ infer
  $A(t)$\\
$\exists$ & from $A(t)$ infer $\exists x.\,A$, the formula ok; from
  $\exists x.\,A$ and from $C$ under the hypothesis $A(x)$, with $x$
  new and not in $G$ or $C$, infer $C$\\
Equality & $t = t$; from $s = t$ and $A(s)$ infer $A(t)$, the
  formula ok\\
Successor & $S\,a = 0 \to \bot$;\quad $S\,a = S\,b \to a = b$\\
Defining equations & for the four initial functions: $z(a,b) = 0$,
  $\sigma(a,b) = S\,a$, $\pi_1(a,b) = a$, $\pi_2(a,b) = b$; for a
  composition $f$ of $g$ with $h_1, h_2$:
  $f(a,b) = g(h_1(a,b), h_2(a,b))$; for a recursion $f$ from $g$,
  $h$ and $h'$: $f(a,0) = g(a,0)$ and
  $f(a, S\,b) = h(h'(a,b), f(a,b))$\\
Number induction & from $A(0)$ and from $A(S\,x)$ under the
  hypothesis $A(x)$, with $x$ new and not in $G$, infer $A(t)$;
  $A$ ok up to $x$\\
Closure & $\mathrm{Clo}_i$, for $i$ below the length of $S$\\
Induction on $P_i$ & $\mathrm{Ind}_i(F)$, for $i$ below the length
  of $S$ and $F$ ok up to its distinguished variable\\
\bottomrule
\end{tabular}
\caption{The rules of the accessibility calculus
(\isn{sit\_derives}), in ordinary notation.  Every rule has the
context $D; G$ in its conclusion; a premise ``under the hypothesis
$A$'' has $G \cup \{A\}$, and a premise with a new variable has that
variable added to $D$.}
\label{fig:srcrules}
\end{figure}

\medskip\noindent\textbf{Derived rules of the calculus}
(\isn{sit\_derives\_sub} and the facts named below).  \lab{hol}
\emph{Let $S$ be a well-formed specification.
\begin{enumerate}
\item Substitution.  If $D; G \srcd{S} C$ and $\sigma$ maps every
  variable of $D$ to a term with its variables in $D'$, then
  $D'; \sigma G \srcd{S} \sigma C$.
\item Weakening of the hypotheses and of the declared variables,
  renaming and the substitution of a term for one variable
  (consequences of part~1), and the cut (by $\to$I and $\to$E)
  (\isn{sit\_weakG}, \isn{sit\_weakD}, \isn{sit\_rename},
  \isn{sit\_subst1}, \isn{sit\_cut}).
\item Equality is symmetric and transitive, and a congruence for
  $S$, for every function symbol, for terms and for formulas
  (\isn{sit\_eq\_sym}, \isn{sit\_eq\_trans}, \isn{sit\_eq\_congS},
  \isn{sit\_eq\_congC}, \isn{sit\_eq\_cong\_tm},
  \isn{sit\_eq\_replB}).
\item The calculus derives the axiom form of number induction for
  every formula of the language of $S$, and the fixed-point
  inversion of every $P_i$ (\isn{sit\_ind\_axiom},
  \isn{sit\_fp\_inv}).
\end{enumerate}}

\pfsketch Part~1 is an induction on the derivation, with the
substitution lifted under each binder; the eigenvariable rules
choose the new variable outside $D'$ and outside the substituted
hypotheses.  Parts~2 and~3 are instances and short derivations.  In
part~4 the axiom form is the rule of number induction applied under
two implication introductions, and the inversion is
$\mathrm{Ind}_i(F)$ at the motive
$F(x) \equiv A_i(x) \wedge \forall y.\,(R_i(y,x) \to P_i(y))$, whose
premise follows from $\mathrm{Clo}_i$.  Every derivable judgment has
its conclusion in the language of $S$ with its free variables in $D$
(\isn{sit\_derives\_ok}).

\paragraph{The translation.}
The translation of terms (\isn{rga.sit\_trt}) is homomorphic, with
$f(s,t)$ sent to the compiled term of $f$ applied to the two
translated arguments.  The translation of formulas
(\isn{rga.sit\_tr}) takes a family $W$ of closed terms of the host's
language, one per predicate symbol:
\begin{align*}
  \trsw{s = t} \;&=\; (\trs{s} = \trs{t}) , &
  \trsw{\bot} \;&=\; (0 = S\,0) , \\
  \trsw{P_i(t)} \;&=\; W_i \cdot \trs{t} , &
  \trsw{A \to B} \;&=\; \ri{\kc k_A}{\vec z}{\trsw{B}} , \\
  \trsw{A \wedge B} \;&=\; \trsw{A} \wedge \trsw{B} , &
  \trsw{A \vee B} \;&=\; \trsw{A} \vee \trsw{B} , \\
  \trsw{\forall x.\,A} \;&=\; \forall x.\,\trsw{A} , &
  \trsw{\exists x.\,A} \;&=\; \neg\forall x.\,\neg\,\trsw{A} .
\end{align*}
In the clause for $\to$, $\vec z$ lists the free variables of $A$ in
the order of their first occurrence, and $\kc k_A$ is the constant
of $\Tu$ given by the function \isn{rga.sig\_kc} at $\vec z$ and
$\trsw{A}$: its template is $\trsw{A}$ with the variables $\vec z$
renamed to the slots, its arity is the length of $\vec z$, and its
rank is one above the largest rank of a constant in the template,
and $0$ if there is none.  This
constant is good in the sense of \S\ref{sec:table}, and its
antecedent at slot terms $\vec u$ is $\trsw{A}$ with $\vec u$ for
$\vec z$.  The fixed points are defined by recursion on the index
(\isn{rga.sit\_W}, \isn{rga.sit\_Phi}, with the equation
\isn{rga.sit\_W\_eq}):
\[
  \WS{i} \;=\; \fix\,\bigl(\lambda w.\,\lambda x.\
     \trsw{A_i}(x) \wedge
     \forall y.\ \ri{\kc k_{R_i}}{\vec z}{w \cdot y}\bigr),
  \qquad W = (\WS{j})_{j < i} ,
\]
and $\trs{C}$ of \S\ref{sec:interp} is $\trsw{C}$ at
$W = (\WS{i})_i$.

\medskip\noindent\textbf{The fixed points}
(\isn{rga.sit\_W\_ok}, \isn{rga.sit\_Phi\_pos},
\isn{rga.sit\_unfold}).  \lab{hol}
\emph{Let $S$ be a well-formed specification and $i$ below its
length.  The term $\WS{i}$ is closed and well-formed in the extended
language of $\Tu$, and its body is positive in the recursion
variable in the full grammar of \S\ref{sec:gfix}.  The body at a
predicate term $Q$ and a point $t$ is the formula
$\trs{A_i}(t) \wedge
\forall y.\ \ri{\kc k_{R_i}}{\vec z}{Q \cdot y}$, where the slots
$\vec z$ are $y$ and $t$ in the order in which $R_i$ mentions its
variables.}

\pfsketch Positivity: the recursion variable occurs once, applied to
the bound variable $y$, in the consequent of a rule-implication
whose slots are variables bound in the body or the point variable;
that is the added clause of the grammar.  The translations of $A_i$
and $R_i$ mention only fixed points of lower index, which are
closed.  The form of the body at $Q$ and $t$ is a computation of
substitutions, which uses that $A_i$ and $R_i$ have no further free
variables.  The body is the translation of the
antecedent of $\mathrm{Clo}_i$ with the recursion variable for $P_i$
(\isn{rga.sit\_body\_id}).

\medskip\noindent\textbf{The substitution lemma for the translation}
(\isn{rga.sit\_tr\_subst}).  \lab{hol}
\emph{Let $W$ be a family of closed well-formed terms, $\Gamma$ a
context well-formed in the extended language, $A$ a source formula
and $\sigma$ a substitution of source terms.  If $\Gamma$ derives in
the host at $\Tu$ that $\trs{\sigma(v)}$ is a number for every free
variable $v$ of $A$, and that every free variable of $\sigma A$ is a
number, then the host derives from $\Gamma$ the formula
$\trsw{A}$ with $\trs{\sigma(v)}$ substituted for each $v$ exactly
when it derives $\trsw{\sigma A}$.}

\pfsketch Induction on $A$, for all $\Gamma$ and $\sigma$.  The two
formulas are equal as terms except at implications: the first has
the constant $\kc k_A$ with the slots $\trs{\sigma(\vec z)}$, and
the second the constant $\kc k_{\sigma A}$, a different code, with
the free variables of $\sigma A$ as slots.  The two antecedents are
interderivable by the induction hypothesis, and so are the two
consequents; each direction is one application of rule (E) at one
constant followed by rule (I) at the other.  Rule (I) asks that the
slots be numbers, which the two number hypotheses of the lemma
supply.  The instances used below are the substitution of a term for
a bound variable and for a named variable (\isn{rga.sit\_tr\_s0},
\isn{rga.sit\_tr\_sg}).

\medskip\noindent\textbf{The closure and induction axioms}
(\isn{rga.sit\_clo\_ax}, \isn{rga.sit\_ind\_ax}).  \lab{hol}
\emph{Let $S$ be a well-formed specification and $i$ below its
length.  In every context the
host at $\Tu$ derives $\trs{\mathrm{Clo}_i}$.  For every formula $F$
of the language of $S$, in every context that is well-formed in the
extended language and derives $z\NN$
for each free variable $z$ of $F$ other than the distinguished one,
the host at $\Tu$ derives $\trs{\mathrm{Ind}_i(F)}$.}

\pfsketch Closure: under the hypothesis $\trs{A_i}(x) \wedge
\forall y.\,\ri{\kc k_{R_i}}{\vec z}{\WS{i} \cdot y}$, which is the
body at $\WS{i}$ and $x$, the folding of the fixed point gives
$\WS{i} \cdot x$
(\isn{rga.sit\_clo\_rule}); rule (I) and the universal introduction
close the axiom.  Induction: assume the translated premise of
$\mathrm{Ind}_i(F)$, \emph{progressiveness} of $F$, and
$\WS{i} \cdot x$ for a number $x$.  The fixed-point rule of the host
(\isn{sgf\_host.sgf\_ir\_gfix}) at the body of $\WS{i}$ with the motive
$\lambda x.\,\trs{F}$ leaves the step: from the body at the motive
and a number $j$, derive $\trs{F}(j)$ (\isn{rga.sit\_ind\_rule}).
The body at the motive is
$\trs{A_i}(j) \wedge \forall y.\,\ri{\kc k_{R_i}}{\vec z}
{(\lambda x.\,\trs{F}) \cdot y}$, and the translated antecedent of
progressiveness at $j$ is the same formula with $\trs{F}(y)$ in the
consequent.  The step lemma (\isn{rga.sit\_step}) converts the body
at the motive into the translated antecedent by one universal
elimination, one rule-implication elimination, a beta conversion of
the consequent and one rule-implication introduction, under the
universal quantifier; the step lemma then eliminates the
rule-implication of progressiveness, whose constant is the code of
the translated antecedent.  The point $j$ enters that constant's
slots by a computation of substitutions: the host's substitution of a
term for a variable commutes with the translation.

\medskip\noindent\textbf{\Cref{thm:interp}}
(\isn{rga.sit\_interp}; the general form is
\isn{rga.sit\_interp\_gen}).

\pfsketch Induction on the derivation, with the context
$\{x\NN : x \in D\} \cup \{\trs{A} : A \in G\}$, which is
well-formed in the extended language because every translation is;
the hypothesis that the members of $G$ are formulas of the language
of $S$ with their free variables in $D$ is carried through the
induction for the scoping lemma.  \emph{Where the number hypotheses come from.}  The host's
universal introduction puts $x\NN$ into the context for the
eigenvariable, and its universal elimination and rule (I) ask for
derivations that a term, or a slot, is a number.  The declared
variables carry exactly these facts: a rule that adds a variable to
$D$ adds its number hypothesis, and a source term with its variables
in $D$ translates to a term that \rga derives to be a number, since
the compiled terms are total.  \emph{The cases.}  The propositional
rules for $\wedge$ and $\vee$ are the host's.  The rules of $\to$
are rules (I) and (E) at $\kc k_A$ (\isn{rga.sit\_tr\_impI},
\isn{rga.sit\_tr\_impE}).  The quantifier rules and the substitution
of equals use the substitution lemma to pass between
$\trs{A}$ at a translated term and $\trs{A(t)}$; the existential
rules are derived for $\neg\forall\neg$ in the gate session.  The
elimination of $\bot$ is ex falso from $0 = S\,0$.  The defining
equations and the successor axioms are derivations of \rga about the
compiled terms, embedded into the host, the successor axioms then
closed by rule (I) (\isn{rga.sit\_ax\_eqs},
\isn{rga.sit\_ax\_suc}).  Number induction is the host's induction
rule for numbers at the motive $\trs{A}$.  The closure and induction
axioms are the facts above.

\medskip\noindent\textbf{Decided matrices}
(\isn{rga.sit\_rgd\_B}, \isn{rga.sit\_rgd\_iff}).  \lab{hol}
\emph{Call a source formula} decided quantifier-free
\emph{(\isn{rga.sit\_dq}) when it is built from equations and $\bot$
by $\wedge$, $\vee$ and $\to$.  Let $A$ be such a formula with its
variables in $D$, let $W$ be a family of closed well-formed terms,
and let $\Gamma$ be a context well-formed in the extended language
that contains $x\NN$ for every $x \in D$.  Then $\Gamma$ derives
that the reading $\rdg{A}$ is decided, and the host at $\Tu$ derives
$\trsw{A}$ from $\Gamma$ exactly when it derives $\rdg{A}$ from
$\Gamma$.}

\pfsketch The reading (\isn{rga.sit\_rgd}) is defined by recursion:
equations, conjunction and disjunction as in the translation,
$\rdg{\bot} = (0 = S\,0)$,
$\rdg{a \to c} = \neg\,\rdg{a} \vee \rdg{c}$,
$\rdg{\forall x.\,A} = \forall x.\,\rdg{A}$ and
$\rdg{\exists x.\,A} = \neg\forall x.\,\neg\,\rdg{A}$.  Decidedness
of the reading uses \rga's rules for decided formulas: equations between numbers are decided, and
$\neg$, $\wedge$, $\vee$ preserve decidedness.  The equivalence is
an induction on $A$.  At an implication, from the rule-implication
and the decidedness of $\rdg{a}$: if $\rdg{a}$ holds, the induction
hypothesis gives $\trsw{a}$, rule (E) gives $\trsw{c}$ and so
$\rdg{c}$; if $\neg\,\rdg{a}$ holds, the left disjunct holds.
Conversely, from the disjunction and the hypothesis $\trsw{a}$ of
rule (I), the left disjunct contradicts $\rdg{a}$, and the right
gives $\trsw{c}$.

\medskip\noindent\textbf{\Cref{cor:interp}}
(\isn{rga.sit\_interp\_dar}, \isn{rga.sit\_consistent}).

\pfsketch Part~1.  The class of the corollary is \isn{rga.sit\_dar}:
formulas built from equations and $\bot$ by $\wedge$, $\vee$,
$\forall$, $\exists$ and by implications between decided
quantifier-free formulas.  An induction on such a formula, with the
previous statement at the implications and the host's rules for
$\wedge$, $\vee$, $\forall$ and $\neg\forall\neg$ elsewhere, shows
that a derivation of the translation gives a derivation of the
reading (\isn{rga.sit\_dar\_rgd}); \cref{thm:interp} supplies the
derivation of the translation.  The reading is a well-formed formula
of \rga.  Without implications the reading and the translation are
the same formula, and \isn{rga.sit\_interp\_ar} is the corollary for
that class.  Part~2 is
\cref{thm:interp} at $C = \bot$, whose translation is $0 = S\,0$,
against the consistency of the host at $\Tu$
(\isn{rga.sgu\_consistent}).

\paragraph{Worked derivations.}
The development derives in the calculus, and pushes through
\cref{thm:interp}: the sentence
$\forall x.\,(x = 0 \vee \exists y.\,x = S\,y)$
(\isn{sit\_zero\_or\_suc}, \isn{rga.sit\_ZS\_host}); totality of the
accessible part of the predecessor relation, $\forall x.\,P_0(x)$,
for the specification \isn{sit\_prS} (\isn{sit\_prS\_all},
\isn{rga.sit\_prS\_host}); and, for the two-stage specification
\isn{sit\_S2} of \S\ref{sec:interp}, well-formedness and the host's
derivations of the translated closure axiom, induction axiom and
fixed-point inversion of the second stage (\isn{sit\_S2\_ok},
\isn{rga.sit\_S2\_clo\_host}, \isn{rga.sit\_S2\_ind\_host},
\isn{rga.sit\_S2\_inv\_host}).  The second stage of \isn{sit\_S2}
has the shape of the pairs of the chain in \S\ref{app:cmp-chain} with
two simplifications: its first stage is the predecessor relation,
and its formula $M$ omits the decided conjunct $Sx \preceq u$ of
$M_u$.  It is an illustration
of the shape, not an instance of a theory of the literature.

\subsubsection{Facts quoted from other sections and from the \iga paper}
\label{app:cmp-quoted}

The remaining statements of \S\ref{sec:compare} with the label
\lab{hol} or \lab{derived} are results of other sections or of the
\iga paper, quoted there without a new proof.
\begin{itemize}
\item \emph{The other direction (\S\ref{sec:cmp-other}).}  The undecided sentence
  of the halting family is \cref{prop:re}
  (\isn{sri\_tab\_rev.sgm\_gfix\_halting\_undecided};
  \S\ref{app:s4-re}), stated at the
  empty bound list, and the disjunction property is \cref{cor:props}
  (\isn{sgf\_hostv.sgf\_disj\_prop}; \S\ref{app:pf-props}).
\item \emph{The consistency sentences.}  That \iga does not derive
  $\ConIGA$ is a theorem of the \iga development
  (\isn{rga.gi\_goedel2\_ConIGA}); that the host at $\Ttr$ derives
  $\ConIGA$ is \cref{thm:conIGA} (\isn{rga.c3\_T\_ConIGA};
  \S\ref{app:tr-conIGA}); and the
  theorem that a derivation of $0 = 1$ in Peano Arithmetic yields a
  derivation of $0 = 1$ in \iga is a theorem of the \iga development
  (\isn{gi.gi\_ConPA\_relative}), whose proof embeds derivations and
  cuts and uses no soundness theorem of \iga.
\end{itemize}

\subsubsection{What is not shown}
\label{app:cmp-not}

\begin{itemize}
\item No ordinal is formalized, and no statement that a classical
  theory does not prove a sentence is a theorem of the development.
  Every
  statement of \S\ref{sec:compare} about an order type, about what a
  classical theory proves or does not prove, and about the agreement
  of the development's codings with those of the sources is cited or
  argued there, with its label, and is not a theorem of the
  development.  For $\WF(\ltk k)$, $\WF(\ltw)$, $\WF(\ltq)$ and the
  termination sentences, the comparisons use the ports of $a[z]$,
  $c^n_v$ and $H$, whose agreement with the source is argued, and no
  agreement of codings (\S\ref{app:cmp-bound}); for $\WF(\ltbh)$ on its
  cited route the agreement of codings is argued.  The theorems of \S\ref{app:cmp-idv}, \S\ref{app:cmp-idw} and
\S\ref{app:cmp-id1} are about derivability predicates of the
development, at every finite level, at $\omega$ and at level~$1$; that
the theorems of the theories $\mathrm{ID}_v$ ($v \le \omega$) satisfy
them is argued in \S\ref{sec:compare} and in full in
\S\ref{app:cmp-prv}, and that a sentence
  satisfies one of them is no statement about $\mathrm{ID}_v$.
\item Part~2 of \cref{prop:calib} is a conditional on a reduction.
  The development instantiates it at \rga's checker only, and no
  theorem of the development supplies a reduction for any checker.
\item \Cref{prop:calib} says what a host derives from a derived
  well-foundedness sentence.  It states no sentence that a host does
  not derive.
\item The proofs of the derived rules of \rga that the proposition
  imports from the \iga development, of the facts behind the
  termination sentences, and of the bridge theorems are not
  transcribed, and the bound theorems of \S\ref{app:cmp-bound} are
  given with the ideas of their proofs only; the bridge theorems of the paragraph on Buchholz's
  terms are given by their statements only.
\item For the interpretation of \S\ref{app:cmp-interp}: no classical
  theory is interpreted, the chain of \S\ref{sec:cmp-chain} from
  \cref{cor:interp} to the theories $\mathrm{ID}_k$ is cited and
  argued there and is not a theorem of the development; the
  mechanized parts of that chain are those that \S\ref{sec:cmp-chain}
  lists, and this appendix does not transcribe them.  The
  cases of the induction of \cref{thm:interp} are named, not
  transcribed.  \Cref{thm:interp} is stated at the universal table
  only.
\item The predicates \isn{rga.gzKit}, \isn{rga.GRedA} and
  \isn{rga.gzIterA} are given above as their definitions state them;
  the reduction sentence and the iteration sentences inside them are
  the definitions \isn{rga.gzRedFA} and \isn{rga.gzItSFA}, which the
  main text displays.
\end{itemize}

\subsection{The comparisons in full: definitions, routes and argued steps}
\label{app:cmp-full}

\S\ref{sec:compare} gives each comparison point by its sentence, the
theorems of HOL behind it and the argued steps by name.  This section
gives the rest: the route to the termination sentences that cites
Theorem~4.0 of~\cite{buchholz87independence} (\S\ref{app:cmp-cited});
the derivability predicates with their language, calculus and axiom
families, and the containment of the theories $\mathrm{ID}_v$,
$v \le \omega$, in them (\S\ref{app:cmp-prv}); the earlier development
at level~$1$ (\S\ref{app:cmp-id1-arg}); the routes for the
well-foundedness sentences (\S\ref{app:cmp-wf}); and the links of the
chain from the theories $\mathrm{ID}_k$ to the host at the universal
table (\S\ref{app:cmp-chain}).  The labels are those of
\S\ref{sec:compare}.  Unlike \S\ref{app:cmp-top}, this section
consists mostly of statements labeled \lab{cited} and \lab{argued};
the proofs of its statements labeled \lab{hol} or \lab{derived} are
sketched in \S\ref{app:cmp-top}.  ``Theorem~4.0'' without a qualifier
is the theorem of the source; its form for the derivability predicates
is \cref{thm:b87}.

\subsubsection{The termination sentences on the cited route}
\label{app:cmp-cited}

This subsection gives the route to the comparison points for the
termination sentences that cites Theorem~4.0 of the source where the
route of \S\ref{sec:cmp-rows} uses \cref{thm:b87}.  The quotation of
the theorem, the derived sentences $\mathit{Ter}_k$,
$\mathit{Ter}_\omega$ and $\mathit{Ter}_{\mathrm U}$, and the bounds
are in the paragraphs ``The cited theorem'', ``The derived
sentences'' and ``The bounds'' of \S\ref{sec:cmp-term}.

\paragraph{The argued steps.}
\lab{argued} Three steps connect the bound
with the cited Theorem~4.0, here for a fixed $k \ge 1$.  The paragraph
``At every finite level'' of \S\ref{app:cmp-prv} reaches the conclusion
of this paragraph without the citation and without steps~2 and~3; the
paragraph ``What the mechanization changes'' there says what stays
argued.
\begin{enumerate}
\item \emph{The reading.}  \lab{cited} The first-order language $L$
  of the source has ``constants for primitive recursive predicates
  (among them the symbol $<$ for the arithmetic `less'
  relation)''~\cite[p.~143]{buchholz87independence}.  \lab{argued} The
  sentence
  $\mathit{Ter}_k$ is read as $\forall n\,\exists j\ P_k(n,j)$, with
  $P_k$ the symbol for the primitive recursive relation
  $f_k(n,j) = 0$.
\item \emph{A step of logic inside $\mathrm{ID}_k$.}  The language
  $L$ lists no equality among its logical constants, so the equality
  used here is one of the predicate symbols.  \lab{cited}
  $\mathrm{ID}_\omega$ ``is an extension of Peano
  Arithmetic''~\cite[p.~144]{buchholz87independence}, and
  $\mathrm{ID}_v$ with $v < \omega$ ``is the same as
  $\mathrm{ID}_\omega$ except that'' the induction axioms for the
  inductively defined predicates are restricted to the levels below
  $v$~\cite[p.~151, Remark]{buchholz87independence}.  \lab{argued} So
  $\mathrm{ID}_k$ proves the reflexivity of that symbol.  Let
  $\hat\varphi_k(n,j)$ be the formula
  $\exists m\,(m' = j \wedge P_k(n', m))$, where $'$ is the successor
  symbol of $L$.  A proof of $\forall n\,\exists j\ P_k(n,j)$ in
  $\mathrm{ID}_k$ yields a proof of
  $\forall n\,\exists j\ \hat\varphi_k(n,j)$: instantiate the outer
  quantifier at $n'$, and from a witness $m$ take $j := m'$.  The
  formula $\hat\varphi_k$ is $\Sigma^0_1$, and it holds in
  $\mathbb{N}$ at $n$, $j$ exactly when $\varphi_k(n,j)$.
\item \emph{The transcription.}  The ports of $a[z]$, $c^n_v$ and $H$
  are the clauses that the source prints.
\end{enumerate}
\lab{cited} If $\mathrm{ID}_k$ proved $\mathit{Ter}_k$ in this
reading, Theorem~4.0 at $v = k$, applied to
$\forall n\,\exists j\ \hat\varphi_k(n,j)$, would give a $p$ with
$\forall n \ge p\ \exists j < H_{D_0 D^n_k 0}(1)\ \varphi_k(n,j)$,
which \isn{rga.b87c\_not\_thm40}, a theorem of HOL, refutes.  \lab{argued} Hence
$\mathrm{ID}_k$ does not prove $\mathit{Ter}_k$.

\paragraph{The uniform sentence on the cited route.}
\lab{argued} The language $L$ has no
function symbol for pairing, so $\mathit{Ter}_{\mathrm U}$ is read as
$\forall k\,\forall n\,\exists j\ P_{\mathrm U}(k,n,j)$ with a
ternary symbol $P_{\mathrm U}$ for the relation
$f_{\mathrm U}(k,n,j) = 0$.  \lab{cited} For $v < \omega$ the theory
$\mathrm{ID}_v$ ``is the same as $\mathrm{ID}_\omega$ except that''
its induction axioms for the inductively defined predicates are
stated for every formula ``and each
$u < v$''~\cite[p.~151, Remark]{buchholz87independence}.
\lab{argued} So the axioms of
$\mathrm{ID}_m$ are among those of $\mathrm{ID}_{m'}$ for
$m \le m' < \omega$, and a proof in $\mathrm{ID}_{<\omega}$, which
uses finitely many axioms, is a proof in some $\mathrm{ID}_m$.  If
$\mathrm{ID}_{<\omega}$ proved $\mathit{Ter}_{\mathrm U}$, then some
$\mathrm{ID}_m$ would prove its instance at the numeral of $m$,
$\forall n\,\exists j\ P_{\mathrm U}(m,n,j)$, and steps~2 and~3 with
Theorem~4.0 at $v = m$ would give a $p$ with
$\forall n \ge p\ \exists j < H_{D_0 D^n_m 0}(1)\ \exists i.\
i + 1 = j \wedge f_{\mathrm U}(m, n+1, i) = 0$, which
\isn{rga.b87c\_not\_thm40\_uni} refutes at $k = m$.  Hence
$\mathrm{ID}_{<\omega}$ does not prove $\mathit{Ter}_{\mathrm U}$.
\lab{cited} ``$\Pi^1_1\text{-}\mathrm{CA}_0$ proves the same
arithmetic sentences as
$\bigcup_{v<\omega} \mathrm{ID}_v$''~\cite[p.~203]{buchholz86new}.
\lab{argued} So $\Pi^1_1\text{-}\mathrm{CA}_0$ does not prove it
either.

\subsubsection{The derivability predicates and the containment of the theories}
\label{app:cmp-prv}

This subsection gives in full the language, the calculus and the
axiom families of the derivability predicates of
\S\ref{sec:cmp-term}, the theorems about these predicates that
\cref{thm:b87} and the paragraph ``The termination sentences'' of
\S\ref{sec:cmp-rows} state, with their controls (the descent and
induction sentences are in \S\ref{app:cmp-wf}), and the argument for
the containment.  The finite levels come first,
then the predicate at $\omega$ and the uniform sentence.

\paragraph{At every finite level.}
For every natural number $v$ the
development carries out section~4 of the source in HOL
(Appendix~\ref{app:cmp-idv}).  The results are Theorem~4.0 at $v$
and the failure of its conclusion for the termination sentences, as
theorems about a derivability predicate that the development
defines, here written $\idvp{v}$, and about the union $\idup$ of
these predicates.  The predicate $\idvp{v}$ is not the theory
$\mathrm{ID}_v$ of the source: its axiom set contains a
transcription of the axioms of $\mathrm{ID}_v$, and more.  The
passage from $\mathrm{ID}_v$ to the predicate is argued, and only
non-derivability passes back along it.

\emph{The language.}  \lab{hol} Terms are built from variables, $0$
and the successor symbol $'$; the \emph{numeral} of $n$ is $0$ under
$n$ successor symbols.  Formulas are in negation normal form: they
are built from atoms and negated atoms by $\wedge$, $\vee$,
$\forall$ and $\exists$, and $\neg A$ denotes the dual of $A$.  The
atoms are
\begin{itemize}
\item $R(t_1, \ldots, t_n)$, with a symbol $R$ for every relation on
  the natural numbers, primitive recursive or not;
\item $N t$, for the auxiliary predicate $N$ of the source's
  infinitary system, which occurs in no axiom below;
\item $P^{\mathfrak A}_s t$ and $P^{\mathfrak A}_{<s} t_0 t_1$, for
  each operator form $\mathfrak A$ and each term $s$, the
  \emph{stage}.
\end{itemize}
An \emph{operator form} is a formula $\mathfrak A(X, Y, y, x)$ built
from the relation atoms, from atoms $X t$ and $\neg X t$ with a unary
predicate variable $X$, and from atoms $Y t_0 t_1$ and
$\neg Y t_0 t_1$ with a binary predicate variable $Y$.  It is
\emph{positive} when no atom $\neg X t$ occurs, and
\emph{well-formed} when it is positive and no variable other than
$y$ and $x$ is free in it (\isn{idv\_opwf}).  \lab{argued} The
reading that the axioms below are written for is an iteration of
inductive definitions: $P^{\mathfrak A}_s$ stands for the least set
$X$ that is closed under $\mathfrak A(X, P^{\mathfrak A}_{<s}, s, x)$
as a condition on $x$, where $P^{\mathfrak A}_{<s}$ collects the
sets of the earlier stages, $P^{\mathfrak A}_{<s} t_0 t_1$ holding
when $t_0 < s$ and $t_1$ lies in $P^{\mathfrak A}_{t_0}$.  The stage
counts the iteration, and the variable $Y$ is the place through
which the definition at one stage mentions the stages before it.
The development defines no structure with this reading, and no
theorem below uses one.  \lab{hol} A \emph{formula of
$L_{\mathrm{ID}}$} is a formula with no atom of $N$ whose atoms of
$P^{\mathfrak A}$ and $P^{\mathfrak A}_<$ are at well-formed operator
forms (\isn{idv\_LID}).

\emph{The calculus and the axioms.}  \lab{hol} The calculus is a
\emph{Tait calculus} (\isn{idv\_pl1}): it derives finite sets of
formulas, read as disjunctions, from the sets that contain some $A$
together with $\neg A$, by rules for $\wedge$, $\vee$, $\forall$
and $\exists$ (the last with an arbitrary term as witness) and by
the cut rule.  The axiom set at the level $v$ (\isn{idv\_ax})
consists of six families.  In them $\mathfrak A$ ranges over the
well-formed operator forms and $F$ over the formulas of
$L_{\mathrm{ID}}$; $\mathfrak A_s(F, x)$ abbreviates
$\mathfrak A(F, P^{\mathfrak A}_{<s}, s, x)$, as in the source; and a
scheme in $F$ stands for its universal closures over the parameters
of $F$.
\begin{itemize}
\item \emph{Arithmetic.}  Every universal closure of a
  quantifier-free formula built from relation atoms that is true in
  $\mathbb{N}$ under every assignment.
\item \emph{Induction.}
  $\neg F(0) \vee \exists x\,(F(x) \wedge \neg F(x')) \vee
  \forall x\,F(x)$.
\item \emph{$(P^{\mathfrak A}.1)$, closure of every stage.}
  $\forall y\,\forall x\,(\neg\mathfrak A_y(P^{\mathfrak A}_y, x)
  \vee P^{\mathfrak A}_y x)$.
\item \emph{$(P^{\mathfrak A}.2)$, induction on the stages below
  $v$.}  For each number $u < v$,
  $\exists x\,(\mathfrak A_u(F, x) \wedge \neg F(x)) \vee
  \forall x\,(\neg P^{\mathfrak A}_u x \vee F(x))$.
\item \emph{$(P^{\mathfrak A}_<)$, the earlier stages.}
  $\forall y\,\forall x_0\,\forall x_1\,
  \bigl((\neg P^{\mathfrak A}_{<y} x_0 x_1 \vee
        (x_0 < y \wedge P^{\mathfrak A}_{x_0} x_1))
   \wedge (\neg (x_0 < y) \vee \neg P^{\mathfrak A}_{x_0} x_1 \vee
        P^{\mathfrak A}_{<y} x_0 x_1)\bigr)$, with the relation
  symbol of the order of the numbers.
\item \emph{Equality.}  For each of the two argument places of
  $P^{\mathfrak A}$ and each of the three of $P^{\mathfrak A}_<$,
  the axiom that the place respects equality, with the relation
  symbol of equality; for the stage of $P^{\mathfrak A}$ it reads
  $\forall y\,\forall z\,\forall x\,(y \neq z \vee
  \neg P^{\mathfrak A}_y x \vee P^{\mathfrak A}_z x)$.
\end{itemize}
Only the fourth family depends on $v$.  $\idvp{v}(A)$ holds when $A$
is a sentence of $L_{\mathrm{ID}}$ and the calculus derives
$\{A, \neg A_1, \ldots, \neg A_r\}$ for some axioms
$A_1, \ldots, A_r$ of the level $v$ (\isn{idv\_prv}), and
$\idup(A)$ holds when $\idvp{v}(A)$ holds for some $v$
(\isn{idu\_prv}); $\idvp{v}(A)$ implies $\idvp{w}(A)$ for
$v \le w$ (\isn{idv\_prv\_mono}).  No family says that a primitive
recursive function is total.  That statement is derived: for every
primitive recursive definition of a binary function $g$,
$\idvp{v}\bigl(\forall x\,\forall y\,\exists z\ G(x,y,z)\bigr)$,
where $G$ is the symbol of the graph of $g$, by induction on the
definition, from the first two families (\isn{idv\_prv\_Tot}).

\lab{argued} Measured against the source's $\mathrm{ID}_v$, the
axiom set has more.  The source has the axioms of Peano Arithmetic
over symbols for primitive recursive predicates; the first family
has a symbol for every relation and every true universal closure of
a quantifier-free formula over these symbols.  Even with the symbols
restricted to primitive recursive relations, the first family
contains every true $\Pi^0_1$ sentence.  So the axiom set is not
recursively enumerable, and $\idvp{v}$ holds of sentences that a
recursively axiomatized theory has no reason to prove.  The other
additions are the parameters in the schemes, the equality family,
and the cut rule and the unrestricted witnesses of the calculus.

\emph{The theorems.}  \lab{hol} Let $\varphi(x,y)$ be a formula built
from relation atoms and their negations by $\wedge$, $\vee$ and
$\exists$.  If $\idvp{v}\bigl(\forall x\,\exists y\,\varphi(x,y)\bigr)$,
then there is a number $p$ such that for every $n \ge p$ some
$j < H_{D_0 D^n_v 0}(1)$ has $\varphi(n,j)$ true in $\mathbb{N}$
(\isn{idv\_thm40}; \cref{thm:b87}, part~1); here $H$ and the terms are
the ports of the paragraph ``The bounds'' of \S\ref{sec:cmp-term}.  The proof follows the source's section~4: an
infinitary system with the rules $\Omega_{u+1}$ for $u < v$, cut
elimination, collapsing, the bound theorem, and the embedding of the
calculus and of each axiom (Appendix~\ref{app:cmp-idv} names every
lemma and every departure from the print).  Let $R_v$ be the symbol
for the relation $f_v(n,j) = 0$.  Then, for every $v$,
\[
  \text{neither}\quad
  \idvp{v}\bigl(\forall x\,\exists y\ R_v(x,y)\bigr)
  \quad\text{nor}\quad
  \idvp{v}\bigl(\forall x\,\exists j\,\exists m\,
     (m' = j \wedge R_v(x', m))\bigr)
\]
(\isn{idv\_not\_B87}).  The second sentence is derivable if the first
is (\isn{idv\_shift}), by step~2 of \S\ref{app:cmp-cited} carried out in the calculus
with the axiom $\forall x\,(x = x)$; and Theorem~4.0 for $\idvp{v}$,
applied to the second sentence, contradicts
\isn{rga.b87c\_not\_thm40} at $k = v$.  The counterparts for the
union of the levels, for the descent sentences and for induction
along a relation are stated where they are used: in the
paragraph ``The uniform sentence'' below and in \S\ref{sec:cmp-wfk} and
\S\ref{sec:cmp-wfw} on $\WF(\ltbh)$, $\WF(\ltk k)$ and $\WF(\ltw)$; the
counterparts for the predicate at $\omega$ are in the paragraph ``The
sentence at $\omega$'' and, for the descent sentences and induction, in
\S\ref{sec:cmp-wfq} on $\WF(\ltq)$.

\lab{hol} Three further theorems guard against a vacuous reading.
No false atomic sentence is derivable: the atom of the empty
relation with no arguments does not satisfy $\idvp{v}$
(\isn{idv\_prv\_sent\_ctrl}), by the embedding into the infinitary
system and the fact that a set of arithmetic formulas which that
system derives at cut degree $1$ has a true member.  Hence for no
sentence $A$ do $\idvp{v}(A)$ and $\idvp{v}(\neg A)$ both hold
(\isn{idv\_prv\_consistent}); this is a theorem of HOL about the
predicate, proved through the infinitary system, and not a derivation
in a host.  And
$\idvp{v}\bigl(\forall x\,\exists y\,(x = y)\bigr)$ holds
(\isn{idv\_prv\_ctrl}), so Theorem~4.0 has a hypothesis that is
satisfied.  The calculus is sound: under every interpretation of
$N$, of the predicates $P^{\mathfrak A}_s$ and
$P^{\mathfrak A}_{<s}$ and of the free variables, a derivable set
has a true member (\isn{idv\_pl1\_sound}).  These theorems state
nothing about $\mathrm{ID}_v$, and none of them states that
$\mathit{Ter}_v$ is true.

\emph{From $\mathrm{ID}_v$ to the predicate.}  \lab{cited} The
language $L_{\mathrm{ID}}$ of the source ``is obtained from $L$ by
adding a binary predicate constant $P^{\mathfrak A}$ and a $3$-ary
predicate constant $P^{\mathfrak A}_<$ for each positive operator
form $\mathfrak A$''; the theory $\mathrm{ID}_\omega$ ``is an
extension of Peano Arithmetic, formulated in the language
$L_{\mathrm{ID}}$'', by the axioms $(P^{\mathfrak A}.1)$,
$(P^{\mathfrak A}.2)$ ``for every $L_{\mathrm{ID}}$-formula $F(x)$''
and
$(P^{\mathfrak A}_<)$~\cite[p.~144]{buchholz87independence}; and
``The theory $\mathrm{ID}_v$ with $v < \omega$ is the same as
$\mathrm{ID}_\omega$ except that the axioms $(P^{\mathfrak A}.2)$
are replaced by'' their instances at the stages $u < v$, ``for each
$L_{\mathrm{ID}}$-formula $F(x)$ and each
$u < v$''~\cite[p.~151, Remark]{buchholz87independence}.
\lab{argued} Read each primitive recursive predicate symbol of $L$
as the symbol of the relation that it denotes, and write every
formula in negation normal form, an implication $A \to B$ as
$\neg A \vee B$.  In this reading, every axiom of $\mathrm{ID}_v$
has its universal closure in the axiom set at the level $v$, or
satisfies $\idvp{v}$: the mathematical axioms of the source's Peano
Arithmetic other than induction are universal closures of
quantifier-free formulas of $L$ (as case~2 of the source's proof of
its Proposition~1 presupposes: ``For any other axiom of PA the
assertion is trivial''~\cite[p.~152]{buchholz87independence}), and
they are true, so they lie in the first family; induction lies in
the second family; $(P^{\mathfrak A}.1)$, the restricted
$(P^{\mathfrak A}.2)$ and $(P^{\mathfrak A}_<)$ are the third,
fourth and fifth families, the biconditional of $(P^{\mathfrak A}_<)$
written as two disjunctions; and should the source's Peano
Arithmetic contain equality axioms for the predicates
$P^{\mathfrak A}$ and $P^{\mathfrak A}_<$, they are the sixth
family.  A derivation in predicate logic becomes a derivation of the
calculus, which has the cut rule.  The source itself passes through
such a calculus: ``By PL1 we denote Tait's calculus for first-order
predicate logic in the language
$L_{\mathrm{ID}}$''~\cite[p.~152]{buchholz87independence}.  Hence
every sentence of $L_{\mathrm{ID}}$ that $\mathrm{ID}_v$ proves
satisfies $\idvp{v}$, in this reading.  The converse fails, by the
additions listed above.  So the transfer runs in one direction: a
sentence that does not satisfy $\idvp{v}$ is not a theorem of
$\mathrm{ID}_v$.

\lab{argued} In the reading of step~1 of \S\ref{app:cmp-cited}, with its symbol $P_k$, the
sentence $\mathit{Ter}_k$ is $\forall x\,\exists y\ R_k(x,y)$.
Hence, for every $k \ge 1$,
$\mathrm{ID}_k$ does not prove $\mathit{Ter}_k$.  This conclusion
uses the reading of step~1 and the containment just argued, and
neither the citation of Theorem~4.0 nor steps~2 and~3.\footnote{One
further reading is argued and is not used for the conclusion: as far
as the ports transcribe the source, the first displayed sentence is
the sentence of the source's Corollary at $v$, up to the shift that
the paragraph ``The bounds'' of \S\ref{sec:cmp-term} records (its matrix at $n+1$ is the
Corollary's at $n$).  The same holds of the first displayed sentence
of the paragraph ``The sentence at $\omega$'' and the Corollary at
$v = \omega$ (\isn{rga.b87cw\_matrix}).}

\paragraph{The sentence at $\omega$.}
\lab{hol} The development carries out
section~4 of the source at $v = \omega$ as well
(Appendix~\ref{app:cmp-idw}), for a derivability predicate $\idwp$ over
the language and calculus of the paragraph ``At every finite level''
(\isn{idw\_prv}).  Its axiom set has the families of the axiom set at a
finite level, with the fourth replaced by $(P^{\mathfrak A}.2)$ with the
stage universally quantified, $\forall y\,\bigl(\exists x\,(\mathfrak
A_y(F, x) \wedge \neg F(x)) \vee \forall x\,(\neg P^{\mathfrak A}_y x
\vee F(x))\bigr)$, for every formula $F$ of $L_{\mathrm{ID}}$, which may
mention $y$ (\isn{idw\_ax}).  As at the finite levels, the axiom set is
not recursively enumerable, and $\idwp$ holds of sentences that a
recursively axiomatized theory has no reason to prove.  Theorem~4.0
holds at $\omega$ for $\idwp$, with the bound $H_{D_0 D^n_\omega 0}(1)$
of the ports (\isn{idw\_thm40}); the proof follows the source's
section~4 at $v = \omega$, with the rules $\Omega_{u+1}$ for every $u$.
Let $R_\omega$ be the symbol for the relation $f_\omega(n,j) = 0$.  Then
\[
  \text{neither}\quad \idwp\bigl(\forall x\,\exists y\ R_\omega(x,y)\bigr) \quad\text{nor}\quad \idwp\bigl(\forall x\,\exists j\,\exists m\,(m' = j \wedge R_\omega(x', m))\bigr)
\]
(\isn{idw\_not\_B87W}): the second is derivable if the first is
(\isn{idw\_shift}), and Theorem~4.0 for $\idwp$, applied to the second,
contradicts \isn{rga.b87c\_not\_thm40W}.  Every sentence that satisfies
$\idup$ satisfies $\idwp$ (\isn{idw\_prv\_of\_idu}), so neither sentence
satisfies $\idup$ (\isn{idw\_not\_B87W\_idu}).  As at the finite levels,
the false atom does not satisfy $\idwp$, no sentence and its negation
both satisfy it, and $\idwp\bigl(\forall x\,\exists y\,(x = y)\bigr)$
holds (\isn{idw\_prv\_sent\_ctrl}, \isn{idw\_prv\_consistent},
\isn{idw\_prv\_ctrl}).

\lab{argued} The containment argument of the
block ``From $\mathrm{ID}_v$ to the predicate'' of the paragraph ``At
every finite level'' applies at $\omega$,
with the source's $(P^{\mathfrak A}.2)$ as the fourth family: in an
instance at a formula that does not mention $y$, the formula is read
with a vacuous variable $y$; and since the schemes carry parameters, the
instances at formulas that mention $y$ follow in the calculus from those
with a parameter in place of $y$, so the two readings of the axiom give
the same theorems.  Hence every sentence of $L_{\mathrm{ID}}$ that
$\mathrm{ID}_\omega$ proves satisfies $\idwp$, in this reading, and, in
the reading of step~1, $\mathrm{ID}_\omega$ does not prove
$\mathit{Ter}_\omega$.  \lab{cited} ``$\mathrm{ID}_\omega$ proves the
same arithmetic sentences as
$(\Pi^1_1\text{-}\mathrm{CA})+\mathrm{BI}$''~\cite[p.~143]{buchholz87independence}.
\lab{argued} So the second theory does not prove $\mathit{Ter}_\omega$
either.  This conclusion uses the reading of step~1, the containment
just argued and the cited conservation result, and neither the citation
of Theorem~4.0 nor steps~2 and~3.  The cited route of the three steps at
$v = \omega$, with \isn{rga.b87c\_not\_thm40W}, gives the same
conclusion.  (The footnote to the paragraph ``At every finite level''
gives the reading of the first displayed sentence as the source's
Corollary at $v = \omega$.)
Appendix~\ref{app:hydra} gives the hydra readings of the sentence at
$\omega$; only hydras whose term lies in the development's notation
system are covered there.

\paragraph{The uniform sentence.}
\lab{hol} For the union of the predicates the development proves
the counterpart of this argument.  Let $R_{\mathrm U}(x,j)$ be the
symbol for the relation ``the definition behind
$F_{\mathrm U} \cdot x \cdot j$ computes $0$'', so that
$R_{\mathrm U}(\langle k,n\rangle, j)$ holds exactly when
$f_{\mathrm U}(k,n,j) = 0$, and let $R'_{\mathrm U}(k,n,j)$ be the
ternary symbol for $f_{\mathrm U}(k,n,j) = 0$.  Then
\[
  \text{neither}\quad
  \idup\bigl(\forall x\,\exists j\ R_{\mathrm U}(x,j)\bigr)
  \quad\text{nor}\quad
  \idup\bigl(\forall k\,\forall n\,\exists j\,\exists m\,
     (m' = j \wedge R'_{\mathrm U}(k,n',m))\bigr)
\]
(\isn{idu\_not\_B87U}).  A derivation lies in one level $w$.  From
the second sentence the calculus derives its instance at the numeral
of $w$ (\isn{idv\_prv\_inst}), which falls under Theorem~4.0 at $w$.
From the first sentence it derives
$\forall n\,\exists j\ R_{\mathrm U}(\langle w,n\rangle, j)$, with
the relation symbol of that matrix (\isn{idv\_pair}): the pairing
function is primitive recursive, so its totality is derived, and a
true quantifier-free closure connects its graph with the matrix;
the shift then gives a sentence under Theorem~4.0 at $w$.  Both
conclusions contradict \isn{rga.b87c\_not\_thm40\_uni} at $k = w$.
\lab{argued} With the containment argued in the paragraph ``At every
finite level'', and since a proof in $\mathrm{ID}_{<\omega}$ is a
proof in some $\mathrm{ID}_m$, every theorem of
$\mathrm{ID}_{<\omega}$ satisfies $\idup$ in the reading of that
paragraph.  So $\mathrm{ID}_{<\omega}$ proves neither of the two
displayed sentences, without the citation of Theorem~4.0.  For
$\mathit{Ter}_{\mathrm U}$ one argued step remains, and it depends
on the reading.  Read with the binary symbol, as
$\forall x\,\exists j\ R_{\mathrm U}(x,j)$, the sentence is the
first displayed one; what is argued is that this is a fair reading
of a sentence whose host form quantifies over $k$ and $n$ and pairs
them by a term.  Read with the ternary symbol, as in \S\ref{app:cmp-cited}, the
sentence is $\forall k\,\forall n\,\exists j\ R'_{\mathrm U}(k,n,j)$,
and the step from it to the second displayed sentence inside
$\mathrm{ID}_m$ is step~2 of \S\ref{app:cmp-cited}; the development
proves the non-derivability of the shifted ternary sentence and has
the shift as a derivation for binary matrices only.

\paragraph{What the mechanization changes.}
At every finite level the
citation of Theorem~4.0 and the transcription step~3 are replaced by
theorems of HOL about the development's own function $H$ and terms
$c^n_v$, and step~2 by a derivation in the development's calculus
(\isn{idv\_shift}).  The fidelity of the ports to the source matters only for reading the
mechanized proof as the source's and the bound as the source's
bound; the conclusion does not use it.  What stays argued at the
finite levels is the reading of step~1, which is about the language
of the print, and the containment of a
transcription of $\mathrm{ID}_v$ in the axiom set.  The same holds
for the uniform sentence, with one more argued step that its paragraph
names, and at $\omega$ for the predicate $\idwp$ of
the paragraph ``The sentence at $\omega$'' (\isn{idw\_shift}), where
the passage from $\mathrm{ID}_\omega$ to
$(\Pi^1_1\text{-}\mathrm{CA})+\mathrm{BI}$ stays cited.  For the
well-foundedness sentences, \S\ref{app:cmp-wf} says what the
theorems about the predicates replace and what stays argued.

\subsubsection{The earlier development at level~1: the predicate and the passage from $\mathrm{ID}_1$}
\label{app:cmp-id1-arg}

The development also
contains an earlier mechanization of the same section at $v = 1$
only (Appendix~\ref{app:cmp-id1}), with a derivability predicate of
its own, here written $\idprv$.  The two are separate developments:
their languages, axiom sets and infinitary systems differ, no
theorem relates $\idprv$ to $\idvp{1}$, and a build-time check
compares one thing only, the bound term $H_{D_0 D^n_1 0}(1)$ in the
two versions of Theorem~4.0, which is the same term.  The language
of $\idprv$ is \emph{stage-free}.  The earlier development is kept
for two things that the general one lacks: a structure that a few
lines describe and in which, by an argument given below, all its
axioms are true; and an argued
passage from $\mathrm{ID}_1$ that shows what a stage-free language costs,
a translation that collapses the stages.  It lacks the levels other
than $1$, the union of the levels, the descent sentences and the
induction sentences.  Its conclusion, that $\mathrm{ID}_1$ does not
prove $\mathit{Ter}_1$, is the case $k = 1$ of the conclusion of \S\ref{app:cmp-prv},
reached a second time.

\emph{The stage-free predicate.}  \lab{hol} Terms, connectives, the
relation atoms and the atoms $N t$ are those of the paragraph ``At
every finite level'' of \S\ref{app:cmp-prv}.  In
the place of the atoms with a stage, the language has one atom
$P^{\mathfrak A} t$ for each operator form $\mathfrak A(X, x)$, which
is built from the relation atoms and from atoms $X t$ and $\neg X t$
and is \emph{positive} when no atom $\neg X t$ occurs: the language
has the predicate of stage $0$ only.  The calculus is the Tait
calculus of that paragraph, over this language (\isn{id1\_pl1}).
The axiom set (\isn{id1\_ax}) is the least set of
sentences that contains
\begin{itemize}
\item every quantifier-free sentence built from relation atoms that
  is true in $\mathbb{N}$;
\item induction, $\neg F(0) \vee \exists x\,(F(x) \wedge \neg F(x'))
  \vee \forall x\,F(x)$, for every formula $F(x)$ of the language
  with only $x$ free;
\item for every positive operator form $\mathfrak A$ with only $x$
  free, the closure axiom
  $\forall x\,(\neg\mathfrak A(P^{\mathfrak A}, x) \vee
  P^{\mathfrak A} x)$ and, for every formula $F(x)$ with only $x$
  free, the induction axiom
  $\exists x\,(\mathfrak A(F, x) \wedge \neg F(x)) \vee
  \forall x\,(\neg P^{\mathfrak A} x \vee F(x))$;
\item for every operator form $\mathfrak A$, the Leibniz axiom
  $\forall x\,\forall y\,(x \neq y \vee \neg P^{\mathfrak A} x \vee
  P^{\mathfrak A} y)$, with the relation symbol of equality;
\end{itemize}
and that contains $\forall x\,C(x)$ whenever it contains $C(n)$ for
every numeral $n$.  By the last clause, as an induction on the number of
quantifiers shows (\lab{argued}), the set contains the universal
closure of every axiom scheme at formulas with parameters, and every
true universal closure of a quantifier-free formula built from
relation atoms.  $\idprv(A)$ holds when $A$ is a sentence and the
calculus derives $\{A, \neg A_1, \ldots, \neg A_r\}$ for some axioms
$A_1, \ldots, A_r$ (\isn{id1\_prv}).

\lab{argued} Measured against the source's $\mathrm{ID}_1$, the predicate
$\idprv$ has more: relation symbols for arbitrary relations and every true
universal closure over them, where the source has the axioms of
Peano Arithmetic over primitive recursive predicates; the predicate
$N$ inside the formulas of the schemes; the Leibniz axioms, where the
source's Peano Arithmetic may or may not have equality axioms for
$P^{\mathfrak A}$; the cut rule; and the closure
of the axiom set under the step from all numeral instances to the
universal sentence.  Even with the relation symbols restricted to
primitive recursive relations, the set contains every true $\Pi^0_1$
sentence, so it is not recursively enumerable.

\emph{The theorems for the stage-free predicate.}  \lab{hol} Let
$\varphi(x,y)$ be as in Theorem~4.0 for $\idvp{v}$.  If the sentence
$\forall x\,\exists y\,\varphi(x,y)$ satisfies $\idprv$, then there is a number $p$ such that for every
$n \ge p$ some $j < H_{D_0 D^n_1 0}(1)$ has $\varphi(n,j)$ true in
$\mathbb{N}$ (\isn{id1\_thm40}); here $H$ and
the terms are the ports of the paragraph ``The bounds'' of \S\ref{sec:cmp-term}.  The proof
follows the source's section~4 at $v = 1$: an infinitary system with
the rule $\Omega_1$, cut elimination, collapsing, the bound theorem,
and the embedding of the calculus and of each axiom
(Appendix~\ref{app:cmp-id1} names every lemma and every departure
from the print).  Let $R_1$ be the symbol for the relation
$f_1(n,j) = 0$.  Then
\[
  \text{neither}\quad
  \idprv\bigl(\forall x\,\exists y\ R_1(x,y)\bigr)
  \quad\text{nor}\quad
  \idprv\bigl(\forall x\,\exists j\,\exists m\,
     (m' = j \wedge R_1(x', m))\bigr)
\]
(\isn{id1\_not\_B87}).  The second sentence is derivable if the first
is (\isn{id1\_B87\_shift}); and Theorem~4.0 for
$\idprv$, applied to the second sentence, contradicts
\isn{rga.b87c\_not\_thm40} at $k = 1$.  Three further theorems guard
against a vacuous reading.  The predicate is consistent: for no
sentence $A$ do $\idprv(A)$ and $\idprv(\neg A)$ both hold
(\isn{id1\_prv\_consistent}); the atom of the empty relation with no arguments,
a false sentence, is not derivable (\isn{id1\_prv\_sent\_ctrl}); and
$\idprv(\forall x\,\exists y\,(x = y))$ holds
(\isn{id1\_prv\_ctrl}).  The calculus is sound: under every
interpretation of $N$ and of the predicates $P^{\mathfrak A}$ by sets
of numbers, a derivable set of sentences has a true member
(\isn{id1\_pl1\_sound}).

\emph{From $\mathrm{ID}_1$ to the stage-free predicate.}
\lab{cited} By the passages quoted above, $\mathrm{ID}_1$ has
$(P^{\mathfrak A}.2)$ at the stage $0$
only~\cite[p.~151, Remark]{buchholz87independence}.  \lab{argued}
Translate a formula of the source's $L_{\mathrm{ID}}$ by collapsing
the stages:
\[
  P^{\mathfrak A}_s t \;\mapsto\; 0 < s \vee P^{\mathfrak A_0} t,
  \qquad
  P^{\mathfrak A}_{<s} t_0 t_1 \;\mapsto\;
     t_0 < s \wedge (0 < t_0 \vee P^{\mathfrak A_0} t_1),
\]
where $\mathfrak A_0$ is the operator form $\mathfrak A$ with $Y$
read as false and $y$ as $0$; the translation commutes with the
connectives and quantifiers and leaves the formulas of $L$ unchanged,
each primitive recursive predicate symbol of $L$ being read as the
symbol of the relation it denotes.
It reads every stage above $0$ as the set of all numbers.  The
translation of a derivation in predicate logic is such a derivation,
and the translation of every axiom of $\mathrm{ID}_1$ satisfies
$\idprv$: the mathematical axioms of the source's Peano Arithmetic
other than induction are universal closures of quantifier-free
formulas of $L$ (as case~2 of the source's proof of its Proposition~1
presupposes: ``For any other axiom of PA the assertion is
trivial''~\cite[p.~152]{buchholz87independence}), and they are true;
induction is translated into induction; $(P^{\mathfrak A}_<)$ becomes
a tautology; $(P^{\mathfrak A}.2)$ at the stage $0$ becomes the
induction axiom for $P^{\mathfrak A_0}$ up to derivable equivalences;
and $(P^{\mathfrak A}.1)$ is trivial at a stage other than $0$ and is
the closure axiom for $P^{\mathfrak A_0}$ at the stage $0$.  Three
points refine this.  The condition $s \neq 0$ is written as the
arithmetic atom $0 < s$, so that the translated formulas are in the
language.  The translated $(P^{\mathfrak A}.1)$ is one sentence with
a universal quantifier over the stage, so its derivation splits on
$y = 0$ and uses the equality axioms for the primitive recursive
symbols and the Leibniz axiom to replace the stage argument.  Two
operator forms with the same $\mathfrak A_0$ share one predicate,
which is harmless for the argument.  Should the source's Peano
Arithmetic contain equality axioms for the predicates
$P^{\mathfrak A}_s$, their translations follow from the Leibniz
axioms and the equality axioms for the primitive recursive symbols.
Hence every sentence of $L$ that
$\mathrm{ID}_1$ proves satisfies $\idprv$.

\lab{argued} The sentence $\mathit{Ter}_1$ in the reading of step~1 of \S\ref{app:cmp-cited}
is the sentence $\forall x\,\exists y\ R_1(x,y)$ of this language
too.  Hence, a second time, $\mathrm{ID}_1$ does not prove
$\mathit{Ter}_1$.  One further fact is argued and is not used for
this conclusion: all axioms of the stage-free set are true in one
structure, the
standard numbers, with $N$ read as the set of all numbers and
$P^{\mathfrak A}$, for a positive $\mathfrak A$ with only $x$ free,
as the least fixed point of $\mathfrak A$ (any set serves for the
other operator forms, which only the Leibniz axioms mention); with
the soundness of the calculus, every sentence that satisfies $\idprv$
is true in that structure.  For the axiom sets with stages the
development defines no such structure.

\subsubsection{The well-foundedness sentences: the routes in full}
\label{app:cmp-wf}

This subsection gives in full the comparisons for the
well-foundedness sentences of the orders $\ltk k$, $\ltbh$, $\ltw$
and $\ltq$, of which \S\ref{sec:cmp-rows} states the theorems about
the predicates and names the argued steps: for each order the cited
route, the route through the predicates, and the place of the order
among the notation systems of the literature (for $\ltq$, one argued
bound from below for its order type).  The comparison for
$\WF(\ltv)$ is complete in \S\ref{sec:cmp-wfv}.

\paragraph{The orders $\ltk k$.}
The comparison for $\WF(\ltk k)$ runs
through Theorem~4.0, like the comparison for the termination
sentence, and uses no ordinal.  \lab{hol} Let $t_k$ be the primitive
recursive test of the order: $t_k(y,x) = 0$ exactly when the pair
$(y,x)$ lies in the relation that the term $\ltk k$ computes, the
relation of its true pairs in the least omega-model
(\isn{rga.pr2fi\_sgcLtIdx}).  Along the sequences of
\S\ref{sec:cmp-term} on the termination sentences, the test fails at two consecutive
members exactly when the sequence has reached $0$: for all $k$, $n$
and $j$,
\[
  t_k\bigl(f_k(n, j+1),\, f_k(n, j)\bigr) \neq 0
  \quad\text{exactly when}\quad f_k(n,j) = 0
\]
(\isn{rga.b87c\_nodesc\_iff}).  With the bound of that subsection,
a failure of descent at the index $m$ of the sequence $n+1$ gives
$H_{D_0 D^n_k 0}(1) \le m + 1$ (\isn{rga.b87c\_bound\_desc}).
\lab{argued} Write $N_k(n,j)$ for the primitive recursive relation
$t_k(f_k(n,j+1), f_k(n,j)) \neq 0$, ``the sequence $n$ does not
descend at $j$''.  A theory that contains Peano Arithmetic and
proves the relation $t_k(y,x) = 0$ well-founded, in the form of
induction along that relation for its formulas, proves
$\forall n\,\exists j\ N_k(n,j)$: by induction along the relation on
$x$ for the statement that every sequence $n$ with $f_k(n,i) = x$ at
some index $i$ has an index $j \ge i$ with $N_k(n,j)$.  The three
argued steps of \S\ref{app:cmp-cited} on the termination sentences then
apply to this sentence, with a symbol for $N_k$ and the formula
$\exists m\,(m' = j \wedge N_k(n', m))$.  \lab{cited} Theorem~4.0 at
$v = k$ would give a $p$ such that for every $n \ge p$ some
$j = m + 1 < H_{D_0 D^n_k 0}(1)$ has $N_k(n+1, m)$, against the
\lab{hol} bound.  \lab{argued} Hence $\mathrm{ID}_k$ does not prove
the classical reading of the sentence that the host at $\Tu$ derives
(\cref{thm:four}, part~2).

\paragraph{The same comparison through the predicates.}
\lab{hol} At
every finite level, the two ingredients of this argument that the
development did not check, the induction along the relation inside
the theory and Theorem~4.0, are theorems about the predicates
$\idvp{v}$ of \S\ref{sec:cmp-term} on the termination sentences.  For a
binary relation symbol $R$, a primitive recursive binary function
$s$ and a formula $F(x)$, write
\[
  \mathrm{TI}(R, F) \;\equiv\;
  \exists x\,\bigl(\forall y\,(\neg R(y,x) \vee F(y)) \wedge
     \neg F(x)\bigr) \;\vee\; \forall x\,F(x)
\]
for the instance at $F$ of induction along $R$, in negation normal
form: if $F$ is \emph{progressive}, that is, holds at $x$ whenever
it holds at every $y$ with $R(y,x)$, then $F$ holds everywhere.  Let
$N^{R,s}(n,j)$ be the symbol for the relation ``$R(s(n,j+1), s(n,j))$
fails'', and let
\[
  F^{R,s}_0(x) \;\equiv\; \forall n\,\forall j\,\bigl(s(n,j) \neq x
     \vee \exists i\ N^{R,s}(n,i)\bigr),
\]
where $s(n,j) \neq x$ is the negated atom of the graph of $s$: every
sequence $s(n, \cdot)$ that passes through $x$ fails to descend at
some index.  \emph{Theorem~(W)}: for every relation $R$, every such
$s$ and every level $v$,
\[
  \idvp{v}\bigl(\mathrm{TI}(R, F^{R,s}_0)\bigr)
  \quad\text{implies}\quad
  \idvp{v}\bigl(\forall n\,\exists j\ N^{R,s}(n,j)\bigr)
\]
(\isn{idv\_W}).  The proof is a derivation in the calculus that
$F^{R,s}_0$ is progressive.  Given $x = s(n,j)$, the derived totality
of $s$ provides a value $x^*$ of $s(n,j+1)$; a true quantifier-free
closure says that either the sequence $n$ fails to descend at $j$ or
$R(x^*, x)$; and in the second case the hypothesis at $y = x^*$
gives an index at which the sequence $n$ fails to descend.  From
$\forall x\,F^{R,s}_0(x)$, instantiated at $s(n,0)$, the conclusion
follows.  Theorem~(W) is an induction along the relation of the kind that the
argued step above uses, carried out at the one formula $F^{R,s}_0$,
which asks for some index of non-descent rather than one at or after
the index where the sequence passes through $x$.

\lab{hol} Let $T_k$ be the relation symbol of $t_k(y,x) = 0$.  At
$R = T_k$ and $s = f_k$ the relation $N^{R,s}$ is $N_k$.  Then, for
every $k$,
\[
  \text{neither}\quad
  \idvp{k}\bigl(\forall n\,\exists j\ N_k(n,j)\bigr)
  \quad\text{nor}\quad
  \idvp{k}\bigl(\forall n\,\exists j\,\exists m\,
     (m' = j \wedge N_k(n', m))\bigr)
\]
(\isn{idv\_not\_desc}), by Theorem~4.0 for $\idvp{k}$ against the
bound \isn{rga.b87c\_bound\_desc}; these two are the \emph{descent
sentences} at $k$, each saying that every sequence fails to descend at
some index; and
\[
  \text{not}\quad \idvp{k}\bigl(\mathrm{TI}(T_k, F^{T_k,f_k}_0)\bigr)
\]
(\isn{idv\_not\_TI\_lv}), since by theorem~(W) and the true
implication from $N_k(n,j)$ to $f_k(n,j) = 0$ the induction sentence
would give $\idvp{k}(\forall x\,\exists y\ R_k(x,y))$
(\isn{idv\_TI\_k\_B87}).  \lab{argued} With the containment of the
paragraph ``At every finite level'' of \S\ref{app:cmp-prv},
$\mathrm{ID}_k$ proves neither the
descent sentence nor the induction sentence, in the reading of that
paragraph.  A theory that proves the relation $t_k(y,x) = 0$
well-founded, in the form of induction along it for the formulas of
its language, proves the induction sentence, which is the instance
at one formula of $L_{\mathrm{ID}}$.  Hence $\mathrm{ID}_k$ does not
prove the classical reading of $\WF(\ltk k)$, on this route without
the citation of Theorem~4.0 and without an unmechanized induction
inside the theory.  What stays argued is that the induction sentence
is an instance of the classical reading of well-foundedness in the
source's sense, the reading of the symbols, and the containment.

\paragraph{The same orders in the literature.}
The following statements
place $\ltk k$ among the notation systems of the literature; the
non-inclusion above does not use them.  \lab{cited} For every
$k \ge 1$, $\mathrm{ID}_k$ does not prove
$\mathrm{PRWO}(\psi_0\varepsilon_{\Omega_k+1})$~\cite[Thm.~3.1]{buchholz86new},
and that ordinal is the norm $\|\mathrm{ID}_k\|$ that the literature
assigns to $\mathrm{ID}_k$~\cite[Ch.~VI, Thm.~1.2(a)]{buchholz81iterated},~\cite[Thm.~3.7]{buchholz86new}.
The source proves its Theorem~3.1 from the Corollary to Theorem~4.0
by a step of the same kind as the argued step above, from the
absence of descending primitive recursive sequences to the
termination of the sequences
$c^n_v[1][2]\cdots[j]$~\cite[p.~204]{buchholz86new}.
\lab{hol} The order $\ltk k$ is the pullback, along the coding,
of the segment of Buchholz's system below $D_0 D_{k+1} 0$.
\lab{argued} That segment is
$\{x \in \mathrm{OT} : o(x) < \psi_0\varepsilon_{\Omega_k+1}\}$, by
one further theorem of the development and one quoted line
of~\cite[p.~206]{buchholz86new}.  The other papers of this series
write the ordinal as $\psi_0(\Omega_{k+1})$; \lab{argued} the two
expressions denote the same ordinal, by~\cite[Lemmas~1.2(h)
and~1.7(b)]{buchholz86new}, and the source does not print the
identity.

\paragraph{The order $\ltbh$.}
The bound theorems of the paragraphs above are about the test of
$\ltk k$.  For $\WF(\ltbh)$ the cited route has the first form of
\S\ref{sec:cmp-how}, through the cited Theorem~3.1 at
$k = 1$ and the statements just listed.  \lab{hol} On codes of terms
of the level-$1$ system, $\ltbh$ is the case $k = 1$
(\isn{rga.oOp\_bh\_bridge}).
\lab{argued} The classical reading of $\WF(\ltbh)$ implies
$\mathrm{PRWO}(\psi_0\varepsilon_{\Omega_1+1})$ over $\mathrm{ID}_1$:
by induction along accessibility, no primitive recursive sequence
that starts at an accessible point descends forever.  Hence
$\mathrm{ID}_1$ does not prove the classical reading of the sentence
that the host at $\Tbh$ derives (\cref{thm:four}, part~1).  This
comparison uses the identification of the segment with the set of
the source and of the development's coding with the source's, both
argued.

\lab{hol} The route of \S\ref{sec:cmp-wfk} through the predicates
ends in a theorem at the levels $0$ and $1$.
Let $T_{\mathrm{BH}}$ be the symbol for the relation that the term
$\ltbh$ computes (\isn{idv\_Lbh\_rel}), and $s_{\mathrm{BH}}$ the
sequence $f_1$ with every member replaced by the code of the same
term in canonical form.  A nonzero member of $s_{\mathrm{BH}}(n,
\cdot)$ is followed by a member below it in that relation
(\isn{idv\_bh\_desc}), so the induction sentence along
$T_{\mathrm{BH}}$ yields the termination sentence of level~$1$ at
every level: $\idvp{v}\bigl(\mathrm{TI}(T_{\mathrm{BH}},
F^{T_{\mathrm{BH}},s_{\mathrm{BH}}}_0)\bigr)$ implies
$\idvp{v}(\forall x\,\exists y\ R_1(x,y))$ (\isn{idv\_TIbh\_B87},
by theorem~(W)).  Since $\idvp{1}$ does not hold of that termination
sentence, and since derivability passes upward in the level,
\[
  \text{for } v \le 1:\quad \text{not}\quad
  \idvp{v}\bigl(\mathrm{TI}(T_{\mathrm{BH}},
     F^{T_{\mathrm{BH}},s_{\mathrm{BH}}}_0)\bigr)
\]
(\isn{idv\_not\_TIbh1}).  Non-derivability passes downward in the
level, so the theorem stops at level~$1$: for $v \ge 2$ the
development states neither that $\idvp{v}$ holds of this induction
sentence nor that it does not.  \lab{argued} With the containment at
$v = 1$, $\mathrm{ID}_1$ does not prove this instance of induction
along the relation of $\ltbh$, and so not the classical reading of
$\WF(\ltbh)$.  This route uses the relation that the term
$\ltbh$ computes as it is, and neither Theorem~3.1 nor an
identification of codings; what it argues is the reading of the
induction sentence and the containment.

\paragraph{The order $\ltw$.}
The comparison follows that for $\ltk k$, with the uniform sequence
in the place of the sequences at one level.  \lab{hol} Let
$t_{\mathrm U}$ be the primitive recursive test of the order $\ltw$:
$t_{\mathrm U}(y,x) = 0$ exactly when $(y,x)$ lies in the relation
that the term $\ltw$ computes (\isn{rga.pr2fi\_sgcLtUIdx}).  For all
$k$, $n$ and $j$,
$t_{\mathrm U}(f_{\mathrm U}(k,n,j+1), f_{\mathrm U}(k,n,j)) \neq 0$
exactly when $f_{\mathrm U}(k,n,j) = 0$
(\isn{rga.b87c\_nodescU\_iff}), and a failure of descent at the index
$m$ of the sequence $(k, n+1)$ gives $H_{D_0 D^n_k 0}(1) \le m + 1$
(\isn{rga.b87c\_bound\_descU}).  \lab{argued} A theory that contains
Peano Arithmetic and proves the relation $t_{\mathrm U}(y,x) = 0$
well-founded, in the form of induction along it, proves that for all
$k$ and $n$ the sequence $(k,n)$ fails to descend at some index, by
the induction of the paragraph ``The orders $\ltk k$'' above.  If
$\mathrm{ID}_{<\omega}$ proved this sentence, the steps of the
paragraph ``The uniform sentence on the cited route'' of
\S\ref{app:cmp-cited} would apply: the proof lies in some $\mathrm{ID}_m$, the instance at
$k = m$ falls under Theorem~4.0 at $v = m$, and the \lab{hol} bound
contradicts its conclusion.  Hence $\mathrm{ID}_{<\omega}$ does not
prove the classical reading of the sentence that the host at $\Tl$
derives (\cref{thm:four}, part~3).  For
$\Pi^1_1\text{-}\mathrm{CA}_0$, the classical reading implies the
same sentence of arithmetic by the elementary step described in
the block ``The base theory of the argued steps'' of \S\ref{sec:cmp-how}, and \lab{cited}
$\Pi^1_1\text{-}\mathrm{CA}_0$ and $\mathrm{ID}_{<\omega}$ prove the
same sentences of arithmetic~\cite[p.~203]{buchholz86new}.
\lab{argued} Hence $\Pi^1_1\text{-}\mathrm{CA}_0$ does not prove the
classical reading either.

\lab{hol} The counterparts for the union $\idup$ of the predicates
are theorems.  Let $T_{\mathrm U}$ be the relation symbol of
$t_{\mathrm U}(y,x) = 0$, $s_{\mathrm U}(x,j)$ the number that the
definition behind $F_{\mathrm U} \cdot x \cdot j$ computes, and
$N_{\mathrm U}$ the relation $N^{T_{\mathrm U}, s_{\mathrm U}}$.
Then
\[
  \text{neither}\quad
  \idup\bigl(\forall x\,\exists j\ N_{\mathrm U}(x,j)\bigr)
  \quad\text{nor}\quad
  \idup\bigl(\forall k\,\forall n\,\exists j\,\exists m\,
     (m' = j \wedge N_{\mathrm U}(\langle k,n'\rangle, m))\bigr),
\]
the second with a ternary relation symbol for its matrix
(\isn{idu\_not\_descU}, against \isn{rga.b87c\_bound\_descU}), and
\[
  \text{not}\quad
  \idup\bigl(\mathrm{TI}(T_{\mathrm U},
      F^{T_{\mathrm U},s_{\mathrm U}}_0)\bigr)
\]
(\isn{idu\_not\_TI\_U}; theorem~(W) holds for the union,
\isn{idu\_W}).  \lab{argued} With the containment, as for the
uniform termination sentence, $\mathrm{ID}_{<\omega}$ proves neither
the descent sentences nor the induction sentence, and so not the
classical reading of $\WF(\ltw)$.  As for $\ltk k$, what stays
argued is the reading of the induction sentence and of the symbols,
and the containment; the passage to
$\Pi^1_1\text{-}\mathrm{CA}_0$ stays the cited conservation result
with the elementary step.

\paragraph{The same order in the literature.}
As for $\ltk k$, the
non-inclusion does not use the following.  \lab{cited}
$\Pi^1_1\text{-}\mathrm{CA}_0$ does not prove
$\mathrm{PRWO}(\psi_0\Omega_\omega)$~\cite[Corollary to
Thm.~3.1]{buchholz86new}.  \lab{hol} The order
$\ltw$ is the pullback of Buchholz's segment below the term
$D_0 D_\omega 0$,
\lab{cited} which has order type
$\psi_0\Omega_\omega$~\cite[Lemma~2.3(b)]{buchholz86new}.

\paragraph{The order $\ltq$.}
No source read for this paper defines a notation system whose levels
are indexed by its own countable terms, and no order type of $\ltq$
is proved.  One comparison is available without an order type; the
paragraph ``A bound from below for the order type'' at the end of
this subsection argues the one statement that the paper makes about
the order type.
By the paragraph ``The sentence at $\omega$'' of
\S\ref{app:cmp-prv}, neither
$\mathrm{ID}_\omega$ nor $(\Pi^1_1\text{-}\mathrm{CA})+\mathrm{BI}$
proves the termination sentence $\mathit{Ter}_\omega$; that paragraph
gives the label of each step, on the route through the predicate
$\idwp$ and on the cited route.  \lab{derived} The
host at $\Tq$ derives $\mathit{Ter}_\omega$ (\isn{rga.sgcw\_B87W}), and
\lab{hol} at every table and bound list, a host that derives
accessibility of every number along $\ltq$ from no hypothesis
derives $\mathit{Ter}_\omega$
(\isn{sgf\_host.sgcw\_lit\_of\_accT}).  For the classical
reading of $\WF(\ltq)$ the comparison runs as for $\ltk k$
above, through Theorem~4.0 applied to a descent
sentence.  \lab{hol} Along each
sequence behind $\mathit{Ter}_\omega$, the test of $\ltq$ fails
between the measured values of two consecutive members exactly when
the sequence has reached $0$ (\isn{rga.b87cw\_nodesc\_iff}; the next
paragraph defines the measured values), and such a failure at the
index $m$ of the sequence $n+1$ gives
$H_{D_0 D^n_\omega 0}(1) \le m + 1$ (\isn{rga.b87cw\_bound\_desc}).
\lab{argued} A theory that contains Peano Arithmetic and proves the
relation of that test well-founded, in the form of induction along it
for its formulas, proves that every such sequence fails to descend at
some index, by the induction of the paragraph ``The orders $\ltk k$''
above.  The three argued steps of
\S\ref{app:cmp-cited} apply to this sentence, and \lab{cited}
Theorem~4.0 at $v = \omega$ then contradicts the \lab{hol} bound.
\lab{argued} Hence $\mathrm{ID}_\omega$ does not prove the classical
reading of $\WF(\ltq)$.  For
$(\Pi^1_1\text{-}\mathrm{CA})+\mathrm{BI}$, the classical reading
implies the same sentence of arithmetic by the elementary step
described in the block ``The base theory of the argued steps'' of
\S\ref{sec:cmp-how}, and \lab{cited} that theory and
$\mathrm{ID}_\omega$ prove the same sentences of
arithmetic~\cite[p.~143]{buchholz87independence}.  \lab{argued} Hence
it does not prove the classical reading either.  The argument uses no
order type of $\ltq$.

\paragraph{The same comparison through the predicate at $\omega$.}
\lab{hol} The theorems of \S\ref{sec:cmp-wfk} and
\S\ref{sec:cmp-wfw} about the predicates have counterparts for the predicate
$\idwp$ of the paragraph ``The sentence at $\omega$'' of
\S\ref{app:cmp-prv}, stated here in the
notation $\mathrm{TI}(R, F)$, $N^{R,s}$ and $F^{R,s}_0$ of
\S\ref{sec:cmp-wfk}.  The relation and the sequence are the
descent data of the no-descent sentence from which the host at $\Tq$
derives $\mathit{Ter}_\omega$ (\cref{prop:calib}, part~1).  In
this paragraph $\ltq$ stands also for the relation symbol of the
primitive recursive test of the order (\isn{idw\_Rq}); the relation
of this symbol is the reading of the comparison of the own-terms
package (\isn{idw\_Rq\_sgq}).  Let $s_q(n,j)$ be the \emph{measured
value} of the pair that the definition behind
$F_\omega \cdot n \cdot j$ computes: the number that the assignment
of that no-descent sentence gives to the pair (\isn{idw\_Sq},
\isn{idw\_Sq\_val}).  Then $N^{\ltq,s_q}(n,j)$ says that the test of
$\ltq$ fails between the measured values at $j+1$ and $j$ of the
sequence $n$.  The test is read on its own definition, through a
fixed embedding into the own terms of the development's port of
Buchholz's terms with the label $\omega$: the measured value
$s_q(n,j)$ is the code of the image of the $j$-th member of the ported sequence $n$ (\isn{rga.sgcw\_od\_read}), the test between two
measured values of one sequence is the order of the port between
the two members (\isn{rga.b87cw\_lt\_read}), and for all $n$ and
$j$,
\[
  N^{\ltq,s_q}(n,j) \quad\text{exactly when}\quad f_\omega(n,j) = 0
\]
(\isn{rga.b87cw\_nodesc\_iff}, \isn{idw\_ND\_q\_iff}).  With the
bound of \S\ref{sec:cmp-term} on the termination sentences,
$N^{\ltq,s_q}(n+1, m)$ gives $H_{D_0 D^n_\omega 0}(1) \le m + 1$
(\isn{rga.b87cw\_bound\_desc}).  Then
\[
  \text{neither}\quad
  \idwp\bigl(\forall n\,\exists j\ N^{\ltq,s_q}(n,j)\bigr)
  \quad\text{nor}\quad
  \idwp\bigl(\forall n\,\exists j\,\exists m\,
     (m' = j \wedge N^{\ltq,s_q}(n', m))\bigr)
\]
(\isn{idw\_not\_descW}), by Theorem~4.0 for $\idwp$ against that
bound.  These are the descent sentences along $\ltq$; like the host's
no-descent sentence, each says that every sequence fails to descend at
some index.  Since the matrix $N^{\ltq,s_q}$ agrees at every pair with the
matrix $R_\omega$ of the termination sentence, this theorem is the
non-derivability of $\forall x\,\exists y\ R_\omega(x,y)$ in the paragraph
``The sentence at $\omega$'' of \S\ref{app:cmp-prv}, read through the test of the order.  Theorem~(W) holds for $\idwp$ at every relation
$R$ and every such $s$: $\idwp\bigl(\mathrm{TI}(R, F^{R,s}_0)\bigr)$
implies $\idwp\bigl(\forall n\,\exists j\ N^{R,s}(n,j)\bigr)$
(\isn{idw\_thmW}).  Hence
\[
  \text{not}\quad
  \idwp\bigl(\mathrm{TI}(\ltq, F^{\ltq,s_q}_0)\bigr)
\]
(\isn{idw\_not\_TI\_q}): the induction sentence along $\ltq$ at the
formula $F^{\ltq,s_q}_0$ does not satisfy $\idwp$.  The three
sentences do not satisfy $\idup$ either
(\isn{idw\_not\_descW\_idu}, \isn{idw\_not\_TI\_q\_idu}).
\lab{argued} That the induction sentence reads $\WF(\ltq)$ at the
formula $F^{\ltq,s_q}_0$, as the instance at one formula of induction
along the relation of the test, and that the axiom set of $\idwp$
contains a transcription of the axioms of $\mathrm{ID}_\omega$, is
argued; so non-derivability passes from $\idwp$ to
$\mathrm{ID}_\omega$, and derivability does not pass.  With this
reading and this containment, $\mathrm{ID}_\omega$ proves neither
the descent sentences nor the induction sentence, and so not the
classical reading of $\WF(\ltq)$, on this route without the citation
of Theorem~4.0 and without an unmechanized induction inside the
theory.  \lab{cited} The step to
$(\Pi^1_1\text{-}\mathrm{CA})+\mathrm{BI}$ is the cited conservation
result~\cite[p.~143]{buchholz87independence}, \lab{argued} with the
elementary step described in the block ``The base theory of the
argued steps'' of \S\ref{sec:cmp-how}.

\paragraph{A bound from below for the order type.}
The paper argues one statement about the order type of the own-terms
order, the bound of \S\ref{sec:cmp-wfq}; no theorem uses it, and the
comparisons above do not.  Of its five steps, the first two are
theorems of the development about the port and the own-terms system,
the third identifies the port with the source, the fourth is cited,
and the fifth concludes.  Call a term of the port a \emph{level-$0$ sum} when every one of its
top summands has level~$0$; the term $0$, which has no summand, is
one.
\begin{enumerate}
\item \lab{hol} \emph{The embedding and its image.}  The map
  \isn{b87w\_embw} (\S\ref{app:cmp-bound}) sends the term $0$ of the
  port to the term $0$ of the own-terms system, and a term with first
  summand $D_u a$ to the own-terms term whose first summand has the
  image of $a$ as its argument and, as its level, the numeral term of
  $k$ when $u$ is a finite level $k$ and one fixed term when $u$ is
  $\omega$; the further summands are mapped in the same way.  The map
  is injective; at all terms $x$ and $y$ of the port, valid or not,
  the image of $x$ is below the image of $y$ in the own-terms
  comparison exactly when $x$ is below $y$ in the comparison of the
  port; and the image of a valid level-$0$ sum is a valid countable
  own-terms term (\isn{bwe\_emb}, which collects three facts of the
  theory that defines the map, among them \isn{b87w\_embw\_lt}).  The
  image is closed downward: if $t$ is a valid countable own-terms
  term and $t$ is below the image of a valid level-$0$ sum, then $t$
  is the image of a valid level-$0$ sum (\isn{bwe\_down}).  The proof
  reads the levels of $t$: by the condition on the sets $G_u$ at
  level~$0$, every level that occurs in such a $t$ is at most the
  fixed term that is the image of $\omega$, and the valid levels up
  to that term are the numeral terms and that term, which are the
  images of the levels of the port.  So the valid level-$0$ sums are
  carried, with the order preserved and reflected, onto an initial
  part of the own-terms order on its valid countable terms.

  The same holds on codes, where the term $\ltq$ computes.  Write
  $c(x)$ for the own-terms code of the image of $x$
  (\isn{bwe\_c\_def}), and call the \emph{field} the set of numbers
  that pass the combined validity test of the own-terms package.
  For valid level-$0$ sums $x$ and $y$, the code $c(x)$ is in the
  field, the reading of $\ltq$ holds between $c(x)$ and $c(y)$
  exactly when $x$ is below $y$ in the port, and $c(x) = c(y)$
  exactly when $x = y$ (\isn{rga.bwe\_code\_emb}).  On the field the
  reading of $\ltq$ is the comparison of the decoded terms
  (\isn{rga.bwe\_fld\_rd}), and decoding is a bijection of the field
  onto the valid countable own-terms terms (\isn{rga.bwe\_fld\_iso}).
  A number outside the field is read as $0$, the code of the least
  term (\isn{rga.bwe\_out}), and no number is below $0$
  (\isn{rga.bwe\_not\_below0}).
\item \lab{hol} \emph{The segment of the port.}  A valid term of the
  port is a level-$0$ sum exactly when it is below $D_1 0$ in the
  comparison of the port (\isn{bwe\_top0\_seg}): a term below
  $D_1 0$ has a first top summand of level~$0$, and validity, by
  which the top summands descend weakly, gives level~$0$ to the
  later ones.  With step~1, the valid terms of the port below
  $D_1 0$ are carried onto an initial part of the own-terms order on
  its valid countable terms.
\item \lab{argued} \emph{The port and the source.}  The port is the
  system $(\mathrm{OT}, <)$ of~\cite{buchholz86new}: the development
  records the match of the terms, the comparison, the sets $G_u$ and
  the ordinal terms with the source's clauses (T1)--(T3),
  (${<}1$)--(${<}3$), (G1)--(G3) and (OT1)--(OT3), clause by clause,
  in the text of the theory that defines the port; this is the
  identification that the paragraphs ``The same orders in the
  literature'' and ``The same order in the literature'' above use.
  Under it the valid terms of the port are the ordinal terms of the
  source, and the segment of step~2 is the source's set
  $\{x \in \mathrm{OT} : x < D_1 0\}$ with its order.  This
  identification is the one argued step about the two systems; the
  development states no theorem about the source's system.
\item \lab{cited} \emph{The order type of the source's segment.}
  ``$\psi_0\varepsilon_{\Omega_\omega+1} =$ the ordertype of
  $(\{x \in \mathrm{OT} : x < D_1 0\}, <)$''~\cite[Lemma~2.3(c)]{buchholz86new}.
\item \lab{argued} \emph{The bound.}  \lab{hol} The own-terms
  comparison is a strict linear order on all terms, and its
  restriction to the valid countable terms is well-founded
  (\isn{otq\_wf\_cnt}), so that restriction has an order type.  By
  steps~1 to~3 the map embeds the segment of step~4 into it, with
  the order preserved.  \lab{argued} Hence the order type of the
  own-terms order on its valid countable terms is at least
  $\psi_0\varepsilon_{\Omega_\omega+1}$.
\end{enumerate}
The argument gives no bound from above.  The image of the segment is
an initial part of the valid countable terms (step~1), and nothing is
shown or argued about the valid countable terms outside the image.
The development proves no order type, of the port, of the own-terms
order or of a segment of either; every statement about an order type
in this paragraph is cited or argued.  The bound is about the
notation order.  It assigns no ordinal to a host, to a table or to a
sentence, and it is not a statement about what a host derives.  Any
further order type or collapsing-function reading of the own-terms
system, and any comparison with theories of inductive definitions
iterated along their own accessible parts, would be a prediction;
the paper makes none.

\subsubsection{The chain from $\mathrm{ID}_k$ to the host at the universal table}
\label{app:cmp-chain}

\S\ref{sec:cmp-chain} shows the chain from the theories
$\mathrm{ID}_k$ to the host at the universal table as a display with
a label on each arrow.  This subsection gives the links in full, for
a fixed $k \ge 1$: the cited theorems, the two argued containments,
and the conclusion.  The source is the
volume~\cite{buchholz81iterated}; its Chapter~V is Buchholz's and
its Chapter~VI Pohlers'.  The calculus, the specifications and
\cref{cor:interp} are those of \S\ref{sec:interp}.

\emph{The cited theorems.}  \lab{cited} Theorem~5.5 of Chapter~VI
reads: ``$\mathrm{ID}_\nu$ is conservative over
$\mathrm{HA}_{<\bar\theta\varepsilon_{\Omega_\nu+1}0}$ with respect
to $\Pi^0_2$-sentences''~\cite[p.~332]{buchholz81iterated}; its
proof takes the sentences in the form $\forall x\,\exists y\,F(x,y)$
``with a quantifierfree formula $F$''.  \lab{cited} The same chapter
says: ``We denote the theory which was needed for the wellordering-
proof in chapter V 3 by $\mathrm{ID}^i_\nu(W)$.  Obviously
$\mathrm{ID}^i_\nu(W)$ is an `accessible part' theory of a very
simple character since we only have to take the accessible part of a
primitive-recursive order relation.  Because already
$\mathrm{ID}^i_\nu(W)$ proves $\mathrm{TI}(\alpha)$ for all
$\alpha < \bar\theta\varepsilon_{\Omega_\nu+1}0$ we get the
following theorem''~\cite[pp.~329--330]{buchholz81iterated}.

\emph{The argued containments.}  \lab{argued} Two containments
connect the cited theorems with the calculus.  Write $\alpha_k$ for
the ordinal named in the quotations at $\nu = k$.
\begin{enumerate}
\item \emph{$\mathrm{HA}_{<\alpha_k}$ in $\mathrm{ID}^i_k(W)$.}
  \lab{cited} The volume says: ``By $\mathrm{TI}(\alpha)$ we denote
  the scheme of transfinite induction along $\tilde{<}$ up to
  $\alpha$'', ``By $\mathrm{PA}_\alpha$ we denote the formal system
  $\mathrm{PA}$ of Peano arithmetic augmented by the scheme
  $\mathrm{TI}(\alpha)$'' and ``By $\mathrm{PA}_{<\alpha}$ we denote
  $\bigcup\{\mathrm{PA}_\xi : \xi < \alpha\}$''~\cite[Ch.~VI, 4.3 and
  the line before it, p.~307]{buchholz81iterated}; it uses
  $\mathrm{HA}_{<\alpha}$ without a separate definition, and the
  proof of its Theorem~4.6 says
  ``$\mathrm{HA}_{<\bar\theta\varepsilon_{\Omega_\nu+1}0}$ is a
  subtheory of
  $\mathrm{PA}_{<\bar\theta\varepsilon_{\Omega_\nu+1}0}$''~\cite[p.~329]{buchholz81iterated}.
  \lab{argued} The step reads $\mathrm{HA}_{<\alpha_k}$ as the same
  system with intuitionistic logic and $\mathrm{TI}(\beta)$ as a
  scheme over the formulas of the language of arithmetic.  It takes
  from the second quotation that $\mathrm{ID}^i_k(W)$, a theory that
  extends intuitionistic arithmetic, proves each of the finitely many
  instances of $\mathrm{TI}(\beta)$, $\beta < \alpha_k$, that a proof
  in $\mathrm{HA}_{<\alpha_k}$ uses.  The volume does not state this
  containment as a numbered result.
\item \emph{$\mathrm{ID}^i_k(W)$ in the accessibility calculus.}
  This containment has six parts.
  \begin{enumerate}
  \item \emph{The axioms of the theory.}  The volume names
    $\mathrm{ID}^i_\nu(W)$ only by the sentence quoted above and does
    not list the axioms of that theory.  \lab{cited} Chapter~V
    introduces sets ``$W_u \subseteq \mathrm{OT}$ ($u \prec \nu$)''
    by two principles $(\mathrm{W1})_\nu$ and $(\mathrm{W2})_\nu$,
    the second ``for all $X$'', with
    $A_u(X) := \{x \in M_u : M_u \cap x \subseteq X\}$ and
    $M_u := \{x : Sx \preceq u \ \&\ \forall v \prec u\,
    (K_v x \subseteq W_v)\}$, and remarks: ``By definition $W_u$ is
    the $\prec$-accessible part of
    $M_u$''~\cite[p.~253]{buchholz81iterated}.  \lab{argued} The
    step reads $\mathrm{ID}^i_k(W)$ as intuitionistic arithmetic in
    the language with predicates for the sets $W_u$, with
    $(\mathrm{W1})$, with $(\mathrm{W2})$ for every formula in the
    place of $X$, and with number induction for every formula.
  \item \emph{The pairs.}  The specification has $k$ pairs, one for
    each stage $u$ (part~(c) numbers the stages):
    $A_u(x) \equiv M_u(x)$ and
    $R_u(y,x) \equiv M_u(y) \wedge y < x$, where $<$ is the order of
    $\mathrm{OT}$.  With
    these pairs the antecedent of $\mathrm{Clo}_u$ is the membership
    of $x$ in $A_u(P_u)$, and $\mathrm{Clo}_u$ and
    $\mathrm{Ind}_u(F)$ are $(\mathrm{W1})$ and $(\mathrm{W2})$ at
    the stage $u$.  \lab{cited} The accessibility form of the volume
    is ``$Ax \wedge (\forall y)(Ryx \to
    Py)$''~\cite[p.~28]{buchholz81iterated}.  \lab{argued} The
    relation $R_u$ mentions the predicates $W_v$ with $v \prec u$
    through $M_u(y)$, and $R_u$ stands to the left of an implication
    in $\mathrm{Clo}_u$ and $\mathrm{Ind}_u(F)$, so these predicates
    occur negatively there, which a well-formed specification
    admits.
  \item \emph{The stages.}  \lab{cited} In Chapter~V, ``$u$, $v$,
    $w$ denote natural
    numbers''~\cite[p.~250]{buchholz81iterated}, and earlier, of the
    same letters: ``in other words we identify $\mathbb N$ and $\tau$
    via $\prec$''~\cite[p.~247]{buchholz81iterated}.
    \lab{argued} The specification takes $\prec$ to be $<$ on
    $\mathbb N$, so that $\tau = \omega$, and $\nu = k$; the stages
    $u \prec k$ are then $0, \ldots, k-1$.  This is an instance of
    the volume's parameter, not a renaming of $k$ stages: clause~1 of
    the order of $\mathrm{OT}$ and the relation $\dot S$ then compare
    every $\Omega_u$ by $<$.  That the cited theorems of Chapter~VI
    hold at this instance is argued.  The calculus has one predicate symbol per
    stage and no stage variable: a quantifier over the stages, as in
    $(\mathrm{W1})$, $(\mathrm{W2})$ and $M_u$, becomes finitely many
    axioms or a finite conjunction, and an atom $W_t\,s$ at a stage
    term $t$, where the language has one, becomes the finite
    disjunction over the stages $u$ of $t = u \wedge P_u(s)$.
  \item \emph{The symbols.}  \lab{cited} The volume's arithmetic has
    ``the recursion equations for all one-place primitive recursive
    functions, the axioms for pairing and projection functions, and
    finally the induction schema for all
    formulas''~\cite[p.~33]{buchholz81iterated}.  \lab{argued} These
    function symbols and the relations $\dot S$, $\dot K$ and
    $\dot\prec$ of the volume's 3.16 are written with compiled
    symbols (for the three relations, those of the paragraph that
    ends this item), and the equations of the volume's arithmetic
    are derived in the calculus from the defining equations and
    number induction.  \lab{cited} The proof of Theorem~5.5
    describes its matrix $F$ by the words quoted above.  The language
    that Chapter~VI defines for its infinitary system has
    ``Constants for all primitive-recursive functions'', with terms
    $f t_1 \ldots t_n$ where ``$f$ is a constant for an $n$-place
    primitive-recursive function'', and ``The equality symbol $=$
    and the inequality symbol
    $\ne$''~\cite[p.~287]{buchholz81iterated}.  \lab{argued} The step
    takes the matrix $F$ to be a quantifier-free formula over
    function constants for primitive recursive functions of any
    arity, with equations and inequalities as atoms; the step writes
    these constants with the two-place compiled symbols and pairing,
    and $s \ne t$ as $\neg(s = t)$, which the class of
    \cref{cor:interp} admits.
  \item \emph{The logic.}  The calculus is natural deduction for
    intuitionistic predicate logic with equality; the derived rules
    of the calculus (\S\ref{sec:interp}) are the checked part of this
    identification.
  \item \emph{The schemes.}  \lab{cited} For the theory
    $\mathrm{ID}_1(\mathfrak A)$ of one inductive definition the
    volume states the induction principle for ``an arbitrary
    formula'' of the expanded language, and ``The induction schema of
    $Z$ is now available for all formulas of the expanded
    language''~\cite[p.~34]{buchholz81iterated}.
    \lab{argued} The calculus has $\mathrm{Ind}_i(F)$ and number
    induction for every formula of the language of $S$.
  \end{enumerate}
  \lab{hol} Part~(b) is mechanized for any three relation symbols.
  Write $s$, $\kappa$ and $\ell$ in the places of $\dot S$, $\dot K$
  and $\dot\prec$.  Then the $k$ pairs $A_u(x) \equiv M_u(x)$ and
  $R_u(y,x) \equiv M_u(y) \wedge \ell(y,x) = 0$, where
  $M_u(x) \equiv s(x,u) = 0 \wedge \bigwedge_{v<u} \forall z\,
  (\kappa(z,\langle v,x\rangle) = 0 \to P_v(z))$, form a well-formed
  specification at every $k$.  At each stage the calculus has its
  closure and induction axioms, and it derives the fixed-point
  inversion (\isn{rga.cv5\_specp\_ok}, \isn{rga.cv5p\_W1},
  \isn{rga.cv5p\_W2\_x}, \isn{rga.cv5p\_W\_inv}).  \lab{argued} Under
  the stage translation of part~(c) these are $(\mathrm{W1})$,
  $(\mathrm{W2})$ and the left-to-right half of the volume's 3.5(a).
  \lab{hol} These facts hold for any three symbols, and the
  consequences of \cref{cor:interp} at the specification with the
  compiled symbols described next are instances of it (\isn{rga.cv5\_interp\_AE},
  \isn{rga.cv5\_interp\_dar}, \isn{rga.cv5\_consistent}).
  \lab{hol} The development also transcribes the notation system of
  Chapter~V into HOL: the terms, the degree $G$, the level $S$, the
  sets $K_u$ and $K^*_u$, the order and
  $\mathrm{OT}$~\cite[pp.~250--251]{buchholz81iterated}, and the
  numbering of 3.16 with the development's pairing.  It defines
  compiled symbols that compute, in HOL, the transcribed $S$,
  membership in $K_u$ and in $K^*_u$, the order and $\mathrm{OT}$,
  and three symbols that take the value $0$ exactly on the relations
  $\dot S$, $\dot K$ and $\dot\prec$ of 3.16
  (\isn{rga.cv5\_Sd\_read}, \isn{rga.cv5\_Kd\_read},
  \isn{rga.cv5\_Ld\_read}).  \lab{argued} That the transcription is
  the volume's is read on the pages.  Two departures are deliberate.
  The relation for $K$ takes the member first,
  $(\ulcorner a\urcorner, \langle u, \ulcorner c\urcorner\rangle)$,
  where the volume's triple is
  $(\ulcorner c\urcorner, u, \ulcorner a\urcorner)$.  The printed
  accessibility form of 3.16 has $\mathfrak M(Q,y,x)$ inside its
  universal quantifier~\cite[p.~257]{buchholz81iterated}; the pairs
  read it as $\mathfrak M(Q,y,z)$, as
  $A_u(X) := \{x \in M_u : M_u \cap x \subseteq X\}$
  has it~\cite[p.~253]{buchholz81iterated}.  \lab{argued} Not shown:
  that the calculus derives the properties of these symbols that the
  well-ordering proof of Chapter~V uses (3.1 to 3.15).  Two primitive
  recursive definitions that agree in HOL are not thereby provably
  equal in arithmetic, so the containment of $\mathrm{ID}^i_k(W)$ in
  the calculus at these symbols stays argued.
\end{enumerate}

\emph{The conclusion.}  \lab{hol} By \cref{cor:interp}, part~1, at
any well-formed specification, a derivation in the calculus of a
sentence $\forall x.\,\exists y.\,F(x,y)$ with $F$ quantifier-free
and without predicate symbols gives a derivation of its reading in
the host at $\Tu$.  \lab{argued} Hence, by the cited Theorem~5.5 and
the two containments: for every finite $k \ge 1$ and every sentence
$\forall x\,\exists y\,F(x,y)$ with $F$ quantifier-free that
$\mathrm{ID}_k$ proves, the host at the universal table derives,
from no hypothesis, the reading in \rga of that sentence with the
terms of $F$ written by the compiled symbols.  In short, and under
the argued links, the host at $\Tu$ derives the readings in \rga of
the $\Pi^0_2$ theorems of $\mathrm{ID}_k$, for each finite $k$.

\subsubsection{What is not shown}
\label{app:cmp-full-not}

Nothing in this section is a theorem of the development except the
statements labeled \lab{hol} or \lab{derived}, and no statement that
a classical theory proves or does not prove a sentence is among
these.  The containments of the theories $\mathrm{ID}_v$,
$v \le \omega$, in the derivability predicates, the readings of the
symbols and of the induction sentences, the agreement of the ports
with the print, the truth of the axioms of the stage-free set in a
structure, the bound from below for the order type of the own-terms
order, and the links of the chain other than \cref{cor:interp}
are argued or cited, as labeled where they stand.

\clearpage
\section{Statements as Checked}
\label{app:stmts}

This appendix prints, under their Isabelle names, the literal
statements of the theorems and definitions that the main text uses,
grouped by section, and then two indexes: for each numbered statement
of the paper the facts behind it, and an alphabetical list of the
names with the page where each is printed.  The text is generated
from the theory sources (Appendix~\ref{app:mech}) and is not edited.
A reader comparing a display of the main text with its statement here
should keep the following conventions in mind.
\begin{itemize}
\item The judgment $\Gamma \hstb{T}{B} \varphi$ is printed as
  \isn{prf\_derives.entails (sri\_host.sri\_derives}~$E$~$\mathit{ar}$~%
  $\mathit{ante}$~$X$~$B$\isn{)}~$\Gamma$~$\varphi$ with the table's
  constants, arities and antecedents in the first three places, the
  extra rule in the fourth, and the bound list in the fifth; the
  empty bound list is $\lambda\_\,\_.\ [\,]$.  Inside a locale the
  same judgment is printed as $\Gamma \vdash \varphi$.
\item $P\ \mathcal{C}[\![\Gamma \vdash c]\!]$ says that the proof list
  $P$ contains the judgment; $P\ \mathcal{P}[\![\Gamma \vdash c]\!]$
  that $P$ is a valid proof ending in it.
\item Variables are de~Bruijn indices: $\mathbf{v}_0$ or
  \isn{trmVar}~$0$ is the variable bound by the nearest binder.  Bold
  symbols are the object language's; $\mathbf{n}\,a$ is the numeral
  of $a$, and in a few statements the numeral of $1$ is printed
  without parentheses as $\mathbf{n}\,\mathit{Suc}~0$.
\item A statement marked ``exported form'' is the statement of a
  locale fact with the locale's predicate as its first hypothesis.
  The thirteen locale predicates themselves are printed through a
  global interpretation and show its prefix \isn{gigc.} on the
  syntax constructors.
\item The paper's rank $\lv(\kc k)$ is the parameter \isn{lv} of the
  table.  A name printed as $k0.0$ or $r0.0$ is Isabelle's rendering
  of a parameter named \isn{k0} or \isn{r0}.
\item In the statements about $\Wri{\kc k}$ (the group for
  \S\ref{sec:using}), \isn{k0} is the constant $\kc k$,
  \isn{sgf\_accW} is $\Wri{\kc k}$, the term
  \isn{sgf\_accBd}~$z$~$(\boldsymbol\lambda c)$ is
  $\forall y.\ \ri{\kc k}{z,y}{c(y)}$, and \isn{bsub}~$u$~$c$ is $c$
  with $u$ substituted for its variable $\mathbf{v}_0$, the paper's
  $c(u)$.  \isn{wfcW (wftx}~$E$\isn{)}~$\Gamma$ says that the context
  $\Gamma$ is well-formed in the extended language.
\item In the statements about the evaluation,
  \isn{rko}~$L$~$\mathit{Kp}$~$s$~$c$~$v$ says that $c$ has the value
  $v$ in $s$ steps, with the level parameter $L$ and the admitted
  constants $\mathit{Kp}$; \isn{rkT} is \isn{rko} at the level
  evaluation \isn{sri\_L} and all constants.
\end{itemize}

\providecommand{\isasymVdash}{\isamath{\Vdash}}
\paragraph{\S\ref{sec:intro} and \S\ref{sec:bg}: facts of the \iga development that the paper quotes.}\leavevmode\par
\phantomsection\label{st:gi-acc-iff-below-pw}%
\isastmt{gi-acc-iff-below-pw}
\phantomsection\label{st:pa-ChkPAr-complete}%
\isastmt{pa-ChkPAr-complete}
\phantomsection\label{st:up-itb-not-omega-sound}%
\isastmt{up-itb-not-omega-sound}
\phantomsection\label{st:gi-ConPA}%
\isastmt{gi-ConPA}
\phantomsection\label{st:gi-ConPA-relative}%
\isastmt{gi-ConPA-relative}

\paragraph{\S\ref{sec:ri}: the rule-implication and its tables.}\leavevmode\par
\phantomsection\label{st:sri-ordv-axioms-def}%
\isastmt{sri-ordv-axioms-def}
\phantomsection\label{st:sri-ordv-num}%
\isastmt{sri-ordv-num}
\phantomsection\label{st:sri-ltR-def}%
\isastmt{sri-ltR-def}
\phantomsection\label{st:sri-ltT-def}%
\isastmt{sri-ltT-def}
\phantomsection\label{st:sri-acc-def}%
\isastmt{sri-acc-def}
\phantomsection\label{st:sri-accPhi-def}%
\isastmt{sri-accPhi-def}
\phantomsection\label{st:sri-tab-axioms-def}%
\isastmt{sri-tab-axioms-def}
\phantomsection\label{st:sri-ok}%
\isastmt{sri-ok}
\phantomsection\label{st:gd-var}%
\isastmt{gd-var}
\phantomsection\label{st:gd-opr}%
\isastmt{gd-opr}
\phantomsection\label{st:gd-all}%
\isastmt{gd-all}
\phantomsection\label{st:gd-inst}%
\isastmt{gd-inst}
\phantomsection\label{st:gd-sp}%
\isastmt{gd-sp}
\phantomsection\label{st:gd-lt}%
\isastmt{gd-lt}
\phantomsection\label{st:gd-ltn}%
\isastmt{gd-ltn}
\phantomsection\label{st:gd-eq}%
\isastmt{gd-eq}
\phantomsection\label{st:gd-eqs}%
\isastmt{gd-eqs}
\phantomsection\label{st:gd-eqn}%
\isastmt{gd-eqn}
\phantomsection\label{st:sri-F-def}%
\isastmt{sri-F-def}
\phantomsection\label{st:sri-I-IB}%
\isastmt{sri-I-IB}
\phantomsection\label{st:sri-IBI}%
\isastmt{sri-IBI}
\phantomsection\label{st:sri-EI}%
\isastmt{sri-EI}
\phantomsection\label{st:sri-IBI+1}%
\isastmtLoc{sri-IBI+1}
\phantomsection\label{st:sri-EI+1}%
\isastmtLoc{sri-EI+1}
\phantomsection\label{st:sri-derives-def}%
\isastmt{sri-derives-def}
\phantomsection\label{st:sgf-gfixI}%
\isastmt{sgf-gfixI}
\phantomsection\label{st:sgf-slot-var}%
\isastmt{sgf-slot-var}
\phantomsection\label{st:sgf-slot-0}%
\isastmt{sgf-slot-0}
\phantomsection\label{st:sgf-slot-S}%
\isastmt{sgf-slot-S}
\phantomsection\label{st:sgf-pos-nf}%
\isastmt{sgf-pos-nf}
\phantomsection\label{st:sgf-pos-app}%
\isastmt{sgf-pos-app}
\phantomsection\label{st:sgf-pos-or}%
\isastmt{sgf-pos-or}
\phantomsection\label{st:sgf-pos-not}%
\isastmt{sgf-pos-not}
\phantomsection\label{st:sgf-pos-all}%
\isastmt{sgf-pos-all}
\phantomsection\label{st:sgf-pos-ri}%
\isastmt{sgf-pos-ri}
\phantomsection\label{st:sgf-neg-nf}%
\isastmt{sgf-neg-nf}
\phantomsection\label{st:sgf-neg-or}%
\isastmt{sgf-neg-or}
\phantomsection\label{st:sgf-neg-not}%
\isastmt{sgf-neg-not}
\phantomsection\label{st:sgf-neg-all}%
\isastmt{sgf-neg-all}
\phantomsection\label{st:sgf-pos-noRI-iff}%
\isastmt{sgf-pos-noRI-iff}
\phantomsection\label{st:sds-pred-body}%
\isastmt{sds-pred-body}
\phantomsection\label{st:sgf-pred-tab}%
\isastmt{sgf-pred-tab}
\phantomsection\label{st:sgv-posP-iff}%
\isastmt{sgv-posP-iff}
\phantomsection\label{st:sri-tab-scanI}%
\isastmt{sri-tab-scanI}

\paragraph{\S\ref{sec:sound}: the evaluation, soundness, completeness, consistency, the empty table.}\leavevmode\par
\phantomsection\label{st:rko-riT}%
\isastmt{rko-riT}
\phantomsection\label{st:sri-T-def}%
\isastmt{sri-T-def}
\phantomsection\label{st:sri-L-def}%
\isastmt{sri-L-def}
\phantomsection\label{st:sri-wstrue-def}%
\isastmt{sri-wstrue-def}
\phantomsection\label{st:sri-owsjt-def}%
\isastmt{sri-owsjt-def}
\phantomsection\label{st:sri-sound-axioms-def}%
\isastmt{sri-sound-axioms-def}
\phantomsection\label{st:sgf-sound}%
\isastmt{sgf-sound}
\phantomsection\label{st:sgf-true-iff}%
\isastmt{sgf-true-iff}
\phantomsection\label{st:sgf-consistent}%
\isastmt{sgf-consistent}
\phantomsection\label{st:sgf-consistent-at}%
\isastmt{sgf-consistent-at}
\phantomsection\label{st:sgf-consistent+1}%
\isastmtLoc{sgf-consistent+1}
\phantomsection\label{st:sgf-consistent-at+1}%
\isastmtLoc{sgf-consistent-at+1}
\phantomsection\label{st:sri-complete-open+1}%
\isastmtLoc{sri-complete-open+1}
\phantomsection\label{st:sri-sound-iff-truths}%
\isastmt{sri-sound-iff-truths}
\phantomsection\label{st:sgf-disj-prop}%
\isastmt{sgf-disj-prop}
\phantomsection\label{st:sgf-not-all-witness}%
\isastmt{sgf-not-all-witness}
\phantomsection\label{st:sgf-ri-iff}%
\isastmt{sgf-ri-iff}
\phantomsection\label{st:sgv-empty-step}%
\isastmt{sgv-empty-step}
\phantomsection\label{st:sgv-empty-iga}%
\isastmt{sgv-empty-iga}
\phantomsection\label{st:sgv-iga-incl-tab}%
\isastmt{sgv-iga-incl-tab}
\phantomsection\label{st:sri-prf-sound}%
\isastmt{sri-prf-sound}
\phantomsection\label{st:sri-I-sound}%
\isastmt{sri-I-sound}
\phantomsection\label{st:sri-E-sound}%
\isastmt{sri-E-sound}
\phantomsection\label{st:sri-E-step}%
\isastmt{sri-E-step}
\phantomsection\label{st:sri-lvl-down}%
\isastmt{sri-lvl-down}
\phantomsection\label{st:sri-lvl-up}%
\isastmt{sri-lvl-up}
\phantomsection\label{st:sri-gd-down}%
\isastmt{sri-gd-down}
\phantomsection\label{st:sri-level-down}%
\isastmt{sri-level-down}
\phantomsection\label{st:sri-acc-conj}%
\isastmt{sri-acc-conj}
\phantomsection\label{st:sri-entails-sub0}%
\isastmt{sri-entails-sub0}
\phantomsection\label{st:sri-ent-sound-at}%
\isastmt{sri-ent-sound-at}

\paragraph{\S\ref{sec:pg}: proof-grounded.}\leavevmode\par
\phantomsection\label{st:sgm-pg-def}%
\isastmt{sgm-pg-def}
\phantomsection\label{st:sgm-pg-iff}%
\isastmt{sgm-pg-iff}
\phantomsection\label{st:sri-tab-re-axioms-def}%
\isastmt{sri-tab-re-axioms-def}
\phantomsection\label{st:sri-tab-re-fin}%
\isastmt{sri-tab-re-fin}
\phantomsection\label{st:sgm-gfix-pg+1}%
\isastmtLoc{sgm-gfix-pg+1}
\phantomsection\label{st:sgd-P0-pg}%
\isastmt{sgd-P0-pg}
\phantomsection\label{st:sgm-gfix-thms-re+1}%
\isastmtLoc{sgm-gfix-thms-re+1}
\phantomsection\label{st:sgd-P0-tab-re}%
\isastmt{sgd-P0-tab-re}
\phantomsection\label{st:sgd-P0-thms-re}%
\isastmt{sgd-P0-thms-re}
\phantomsection\label{st:sgm-gfix-halting-undecided+1}%
\isastmtLoc{sgm-gfix-halting-undecided+1}
\phantomsection\label{st:sgm-gfix-no-biv+1}%
\isastmtLoc{sgm-gfix-no-biv+1}
\phantomsection\label{st:sgd-P0-halting-undecided}%
\isastmt{sgd-P0-halting-undecided}
\phantomsection\label{st:sgd-P0-no-biv}%
\isastmt{sgd-P0-no-biv}
\phantomsection\label{st:sgd-P0-ati-not-admissible}%
\isastmt{sgd-P0-ati-not-admissible}

\paragraph{\S\ref{sec:controls}: the controls.}\leavevmode\par
\phantomsection\label{st:sct-derives-def}%
\isastmt{sct-derives-def}
\phantomsection\label{st:sct-rows-eq+1}%
\isastmtLoc{sct-rows-eq+1}
\phantomsection\label{st:sct-ante-def}%
\isastmt{sct-ante-def}
\phantomsection\label{st:sct-other-conds}%
\isastmt{sct-other-conds}
\phantomsection\label{st:sct-not-gd}%
\isastmt{sct-not-gd}
\phantomsection\label{st:sct-not-tab}%
\isastmt{sct-not-tab}
\phantomsection\label{st:sct-gd-curry}%
\isastmt{sct-gd-curry}
\phantomsection\label{st:sca-lt-def}%
\isastmt{sca-lt-def}
\phantomsection\label{st:sca-Q-def}%
\isastmt{sca-Q-def}
\phantomsection\label{st:sca-B-def}%
\isastmt{sca-B-def}
\phantomsection\label{st:sca-body-def}%
\isastmt{sca-body-def}
\phantomsection\label{st:sca-ante-def}%
\isastmt{sca-ante-def}
\phantomsection\label{st:sca-ordv}%
\isastmt{sca-ordv}
\phantomsection\label{st:sca-not-wf}%
\isastmt{sca-not-wf}
\phantomsection\label{st:sca-other-conds}%
\isastmt{sca-other-conds}
\phantomsection\label{st:sca-gd}%
\isastmt{sca-gd}
\phantomsection\label{st:sca-not-acc}%
\isastmt{sca-not-acc}
\phantomsection\label{st:sca-not-tab}%
\isastmt{sca-not-tab}
\phantomsection\label{st:sca-tab-iff-wf}%
\isastmt{sca-tab-iff-wf}
\phantomsection\label{st:sca-yablo}%
\isastmt{sca-yablo}
\phantomsection\label{st:sca-aux-tab}%
\isastmt{sca-aux-tab}
\phantomsection\label{st:sca-aux-bot}%
\isastmt{sca-aux-bot}
\phantomsection\label{st:sca-aux-not-ordv}%
\isastmt{sca-aux-not-ordv}
\phantomsection\label{st:sca-not-tab-sound}%
\isastmt{sca-not-tab-sound}
\phantomsection\label{st:scs-IB}%
\isastmt{scs-IB}
\phantomsection\label{st:scs-derives-def}%
\isastmt{scs-derives-def}
\phantomsection\label{st:scs-ante-def}%
\isastmt{scs-ante-def}
\phantomsection\label{st:scs-host}%
\isastmt{scs-host}
\phantomsection\label{st:scs-tab}%
\isastmt{scs-tab}
\phantomsection\label{st:scs-curry}%
\isastmt{scs-curry}
\phantomsection\label{st:scs-sound}%
\isastmt{scs-sound}
\phantomsection\label{st:scs-consistent}%
\isastmt{scs-consistent}
\phantomsection\label{st:scs-strict-consistent}%
\isastmt{scs-strict-consistent}
\phantomsection\label{st:scs-Y-not-N}%
\isastmt{scs-Y-not-N}
\phantomsection\label{st:scs-C-not-derivable}%
\isastmt{scs-C-not-derivable}
\phantomsection\label{st:scs-conditional}%
\isastmt{scs-conditional}

\paragraph{\S\ref{sec:using}: the derived rules for $W$ and the predecessor table.}\leavevmode\par
\phantomsection\label{st:sgr-acc-ind}%
\isastmt{sgr-acc-ind}
\phantomsection\label{st:sgr-BdE0}%
\isastmt{sgr-BdE0}
\phantomsection\label{st:sgr-RI-to-D}%
\isastmt{sgr-RI-to-D}
\phantomsection\label{st:sgr-D-to-RI}%
\isastmt{sgr-D-to-RI}
\phantomsection\label{st:sgr-predR-def}%
\isastmt{sgr-predR-def}
\phantomsection\label{st:sgr-pred-W-iff-acc}%
\isastmt{sgr-pred-W-iff-acc}
\phantomsection\label{st:sgr-pred-acc-all}%
\isastmt{sgr-pred-acc-all}
\phantomsection\label{st:sgf-acc-ir-gfix}%
\isastmt{sgf-acc-ir-gfix}
\phantomsection\label{st:sgf-pred}%
\isastmt{sgf-pred}
\phantomsection\label{st:sgf-acc-W-intro}%
\isastmt{sgf-acc-W-intro}
\phantomsection\label{st:sgf-acc-W-zero}%
\isastmt{sgf-acc-W-zero}
\phantomsection\label{st:sgf-acc-W-suc}%
\isastmt{sgf-acc-W-suc}
\phantomsection\label{st:sgf-acc-W-all}%
\isastmt{sgf-acc-W-all}
\phantomsection\label{st:sgfpred-W-all}%
\isastmt{sgfpred-W-all}
\phantomsection\label{st:sgf-acc-TI}%
\isastmt{sgf-acc-TI}
\phantomsection\label{st:sgf-acc-C-step}%
\isastmt{sgf-acc-C-step}
\phantomsection\label{st:sgf-acc-no-self-succ}%
\isastmt{sgf-acc-no-self-succ}
\phantomsection\label{st:sgfpred-no-self-succ}%
\isastmt{sgfpred-no-self-succ}
\phantomsection\label{st:gi-WF-omega}%
\isastmt{gi-WF-omega}

\paragraph{\S\ref{sec:veblen}: the Veblen order.}\leavevmode\par
\phantomsection\label{st:trmWF-def}%
\isastmt{trmWF-def}
\phantomsection\label{st:trmNatD-def}%
\isastmt{trmNatD-def}
\phantomsection\label{st:sgv-ante-def}%
\isastmt{sgv-ante-def}
\phantomsection\label{st:vAcc-def}%
\isastmt{vAcc-def}
\phantomsection\label{st:sgv-T1-WF}%
\isastmt{sgv-T1-WF}
\phantomsection\label{st:gi-not-WF-gamma0}%
\isastmt{gi-not-WF-gamma0}
\phantomsection\label{st:sgv-WF-gamma0}%
\isastmt{sgv-WF-gamma0}
\phantomsection\label{st:sgv-WF-gamma0+2}%
\isastmtLoc{sgv-WF-gamma0+2}
\phantomsection\label{st:sgv-separation}%
\isastmt{sgv-separation}
\phantomsection\label{st:sgv-tables-separation}%
\isastmt{sgv-tables-separation}
\phantomsection\label{st:sgv-Lgen}%
\isastmt{sgv-Lgen}
\phantomsection\label{st:sgv-giv-incl}%
\isastmt{sgv-giv-incl}

\paragraph{\S\ref{sec:four}: four further notation orders.}\leavevmode\par
\phantomsection\label{st:sgb-ante-def}%
\isastmt{sgb-ante-def}
\phantomsection\label{st:sgb-ar-def}%
\isastmt{sgb-ar-def}
\phantomsection\label{st:sgb-WF-bh}%
\isastmt{sgb-WF-bh}
\phantomsection\label{st:sgb-T-WF}%
\isastmt{sgb-T-WF}
\phantomsection\label{st:sgs-not-WF-bOpC}%
\isastmt{sgs-not-WF-bOpC}
\phantomsection\label{st:sgs-separation-bh}%
\isastmt{sgs-separation-bh}
\phantomsection\label{st:sgo-M}%
\isastmt{sgo-M}
\phantomsection\label{st:sgo-WF-otk}%
\isastmt{sgo-WF-otk}
\phantomsection\label{st:rku-E-def}%
\isastmt{rku-E-def}
\phantomsection\label{st:rku-T-def}%
\isastmt{rku-T-def}
\phantomsection\label{st:rku-ar-def}%
\isastmt{rku-ar-def}
\phantomsection\label{st:rku-lv-def}%
\isastmt{rku-lv-def}
\phantomsection\label{st:rku-ante-def}%
\isastmt{rku-ante-def}
\phantomsection\label{st:sgu-WF-otk}%
\isastmt{sgu-WF-otk}
\phantomsection\label{st:sgs-not-WF-oOpCK}%
\isastmt{sgs-not-WF-oOpCK}
\phantomsection\label{st:sgs-separation-otk}%
\isastmt{sgs-separation-otk}
\phantomsection\label{st:sgl-ante0-def}%
\isastmt{sgl-ante0-def}
\phantomsection\label{st:sgl-ar0-def}%
\isastmt{sgl-ar0-def}
\phantomsection\label{st:sgl-rk0-def}%
\isastmt{sgl-rk0-def}
\phantomsection\label{st:sgl-tab}%
\isastmt{sgl-tab}
\phantomsection\label{st:sgl-not-old}%
\isastmt{sgl-not-old}
\phantomsection\label{st:sgl-WF-omega-tab}%
\isastmt{sgl-WF-omega-tab}
\phantomsection\label{st:sgs-not-WF-oOpC}%
\isastmt{sgs-not-WF-oOpC}
\phantomsection\label{st:sgs-separation-omega}%
\isastmt{sgs-separation-omega}
\phantomsection\label{st:sgq-ante0-def}%
\isastmt{sgq-ante0-def}
\phantomsection\label{st:sgq-acc-all}%
\isastmt{sgq-acc-all}
\phantomsection\label{st:sgcw-WF-q}%
\isastmt{sgcw-WF-q}
\phantomsection\label{st:sgs-rel-sgq}%
\isastmt{sgs-rel-sgq}
\phantomsection\label{st:sgs-not-WF-sgq}%
\isastmt{sgs-not-WF-sgq}
\phantomsection\label{st:sgs-not-acc-sgq}%
\isastmt{sgs-not-acc-sgq}
\phantomsection\label{st:sgs-separation-q}%
\isastmt{sgs-separation-q}
\phantomsection\label{st:sgs-separation-acc-q}%
\isastmt{sgs-separation-acc-q}
\phantomsection\label{st:sgq-wf}%
\isastmt{sgq-wf}
\phantomsection\label{st:sgq-wf-terms}%
\isastmt{sgq-wf-terms}
\phantomsection\label{st:otq-wf-cnt}%
\isastmt{otq-wf-cnt}
\phantomsection\label{st:gi-not-WF-of-emb}%
\isastmt{gi-not-WF-of-emb}
\phantomsection\label{st:sgcw-WF-of-acc}%
\isastmt{sgcw-WF-of-acc}

\paragraph{\S\ref{sec:conIGA}: \iga's consistency sentence.}\leavevmode\par
\phantomsection\label{st:cEq01-def}%
\isastmt{cEq01-def}
\phantomsection\label{st:ConIGA-def}%
\isastmt{ConIGA-def}
\phantomsection\label{st:trmTr-def}%
\isastmt{trmTr-def}
\phantomsection\label{st:HypT-def}%
\isastmt{HypT-def}
\phantomsection\label{st:c3-ante-def}%
\isastmt{c3-ante-def}
\phantomsection\label{st:c3-ar-def}%
\isastmt{c3-ar-def}
\phantomsection\label{st:c3-T-ConIGA}%
\isastmt{c3-T-ConIGA}
\phantomsection\label{st:gi-goedel2-ConIGA}%
\isastmt{gi-goedel2-ConIGA}
\phantomsection\label{st:c3-ConIGA}%
\isastmt{c3-ConIGA}
\phantomsection\label{st:c3-separation}%
\isastmt{c3-separation}
\phantomsection\label{st:c3-sound}%
\isastmt{c3-sound}
\phantomsection\label{st:c3-consistent}%
\isastmt{c3-consistent}
\phantomsection\label{st:c3-IGA-consistent-via-ConIGA}%
\isastmt{c3-IGA-consistent-via-ConIGA}
\phantomsection\label{st:cmp-eq-num}%
\isastmt{cmp-eq-num}
\phantomsection\label{st:iWft-closed}%
\isastmt{iWft-closed}

\paragraph{\S\ref{sec:goedel} and \S\ref{sec:family}: second incompleteness and the family.}\leavevmode\par
\phantomsection\label{st:hg2-goedel2}%
\isastmt{hg2-goedel2}
\phantomsection\label{st:hg2-goedel2-fin+1}%
\isastmtLoc{hg2-goedel2-fin+1}
\phantomsection\label{st:c3x-hostLg-faithful-fin+1}%
\isastmtLoc{c3x-hostLg-faithful-fin+1}
\phantomsection\label{st:c3xPhi-def}%
\isastmt{c3xPhi-def}
\phantomsection\label{st:c3xTr-def}%
\isastmt{c3xTr-def}
\phantomsection\label{st:stwS}%
\isastmt{stwS}
\phantomsection\label{st:stwT-def}%
\isastmt{stwT-def}
\phantomsection\label{st:stwE-def}%
\isastmt{stwE-def}
\phantomsection\label{st:stwAr-def}%
\isastmt{stwAr-def}
\phantomsection\label{st:stwLv-def}%
\isastmt{stwLv-def}
\phantomsection\label{st:stwAnte-def}%
\isastmt{stwAnte-def}
\phantomsection\label{st:stw-T-0}%
\isastmt{stw-T-0}
\phantomsection\label{st:stw-step}%
\isastmt{stw-step}
\phantomsection\label{st:stw-goedel2}%
\isastmt{stw-goedel2}
\phantomsection\label{st:stw-pair}%
\isastmt{stw-pair}
\phantomsection\label{st:stw-incl}%
\isastmt{stw-incl}
\phantomsection\label{st:stw-incl-entails}%
\isastmt{stw-incl-entails}
\phantomsection\label{st:stw-incl-le}%
\isastmt{stw-incl-le}
\phantomsection\label{st:stw-faithful}%
\isastmt{stw-faithful}
\phantomsection\label{st:stw-consistent}%
\isastmt{stw-consistent}
\phantomsection\label{st:stuE-def}%
\isastmt{stuE-def}
\phantomsection\label{st:stu-E-Union}%
\isastmt{stu-E-Union}
\phantomsection\label{st:stu-tab-lv}%
\isastmt{stu-tab-lv}
\phantomsection\label{st:stu-tab}%
\isastmt{stu-tab}
\phantomsection\label{st:stu-sound}%
\isastmt{stu-sound}
\phantomsection\label{st:stu-consistent}%
\isastmt{stu-consistent}
\phantomsection\label{st:stu-incl}%
\isastmt{stu-incl}
\phantomsection\label{st:stu-incl-entails}%
\isastmt{stu-incl-entails}
\phantomsection\label{st:stu-step}%
\isastmt{stu-step}
\phantomsection\label{st:stu-pair}%
\isastmt{stu-pair}
\phantomsection\label{st:hg2-goedel2-host}%
\isastmt{hg2-goedel2-host}
\phantomsection\label{st:c3x-ix-fin}%
\isastmt{c3x-ix-fin}

\paragraph{\S\ref{sec:level} and \S\ref{sec:open}: the level table.}\leavevmode\par
\phantomsection\label{st:lvnTO-def}%
\isastmt{lvnTO-def}
\phantomsection\label{st:lvnG-def}%
\isastmt{lvnG-def}
\phantomsection\label{st:lvnKU-def}%
\isastmt{lvnKU-def}
\phantomsection\label{st:lvnKH-def}%
\isastmt{lvnKH-def}
\phantomsection\label{st:lvnAnte-def}%
\isastmt{lvnAnte-def}
\phantomsection\label{st:lvnAr-def}%
\isastmt{lvnAr-def}
\phantomsection\label{st:lvnLv-def}%
\isastmt{lvnLv-def}
\phantomsection\label{st:lvn-tab}%
\isastmt{lvn-tab}
\phantomsection\label{st:lvnB-def}%
\isastmt{lvnB-def}
\phantomsection\label{st:lvnL-def}%
\isastmt{lvnL-def}
\phantomsection\label{st:lvnCon-def}%
\isastmt{lvnCon-def}
\phantomsection\label{st:lvnOK-def}%
\isastmt{lvnOK-def}
\phantomsection\label{st:lvnOK-empty}%
\isastmt{lvnOK-empty}
\phantomsection\label{st:lvnOK-B}%
\isastmt{lvnOK-B}
\phantomsection\label{st:lvbd-OK-iff}%
\isastmt{lvbd-OK-iff}
\phantomsection\label{st:lvbd-not-OK-Suc}%
\isastmt{lvbd-not-OK-Suc}
\phantomsection\label{st:lvp-Con}%
\isastmt{lvp-Con}
\phantomsection\label{st:lvp-Con0}%
\isastmt{lvp-Con0}
\phantomsection\label{st:lvn-L0}%
\isastmt{lvn-L0}
\phantomsection\label{st:lvn-cross}%
\isastmt{lvn-cross}
\phantomsection\label{st:lvn-cross-not}%
\isastmt{lvn-cross-not}
\phantomsection\label{st:lvn-cross-iff}%
\isastmt{lvn-cross-iff}
\phantomsection\label{st:lvn-cross-pair}%
\isastmt{lvn-cross-pair}
\phantomsection\label{st:lvp-pair}%
\isastmt{lvp-pair}
\phantomsection\label{st:lvn-goedel2}%
\isastmt{lvn-goedel2}
\phantomsection\label{st:lvn-faithful}%
\isastmt{lvn-faithful}
\phantomsection\label{st:lvn-consistent}%
\isastmt{lvn-consistent}
\phantomsection\label{st:lvn-incl-le}%
\isastmt{lvn-incl-le}
\phantomsection\label{st:lvn-incl-unres}%
\isastmt{lvn-incl-unres}
\phantomsection\label{st:c3xF-def}%
\isastmt{c3xF-def}
\phantomsection\label{st:lvpCT-def}%
\isastmt{lvpCT-def}
\phantomsection\label{st:lvw-GP-def}%
\isastmt{lvw-GP-def}
\phantomsection\label{st:lvw-FI-def}%
\isastmt{lvw-FI-def}
\phantomsection\label{st:lvw-FO-def}%
\isastmt{lvw-FO-def}
\phantomsection\label{st:lvw-SinS-def}%
\isastmt{lvw-SinS-def}
\phantomsection\label{st:lvw-SoutS-def}%
\isastmt{lvw-SoutS-def}
\phantomsection\label{st:lvw-SinBS-def}%
\isastmt{lvw-SinBS-def}
\phantomsection\label{st:lvw-SoutBS-def}%
\isastmt{lvw-SoutBS-def}
\phantomsection\label{st:lvw-Sin}%
\isastmt{lvw-Sin}
\phantomsection\label{st:lvw-Sout}%
\isastmt{lvw-Sout}
\phantomsection\label{st:lvw-SinB}%
\isastmt{lvw-SinB}
\phantomsection\label{st:lvw-SoutB}%
\isastmt{lvw-SoutB}
\phantomsection\label{st:lvw-SinB-B}%
\isastmt{lvw-SinB-B}
\phantomsection\label{st:lvw-SoutB-B}%
\isastmt{lvw-SoutB-B}
\phantomsection\label{st:lvbd-SinB-of-S}%
\isastmt{lvbd-SinB-of-S}
\phantomsection\label{st:lvbd-SoutB-of-S}%
\isastmt{lvbd-SoutB-of-S}

\paragraph{\S\ref{sec:lanecnf}: bounds along a notation order.}\leavevmode\par
\phantomsection\label{st:sri-cnfP-def}%
\isastmt{sri-cnfP-def}
\phantomsection\label{st:sri-cnf-lt-def}%
\isastmt{sri-cnf-lt-def}
\phantomsection\label{st:sri-cnfR-def}%
\isastmt{sri-cnfR-def}
\phantomsection\label{st:lvgB-def}%
\isastmt{lvgB-def}
\phantomsection\label{st:lvgCon-def}%
\isastmt{lvgCon-def}
\phantomsection\label{st:lvgAccLaw-def}%
\isastmt{lvgAccLaw-def}
\phantomsection\label{st:lvgOK-def}%
\isastmt{lvgOK-def}
\phantomsection\label{st:lvg0-def}%
\isastmt{lvg0-def}
\phantomsection\label{st:lvg-def}%
\isastmt{lvg-def}
\phantomsection\label{st:lvg-axioms-def}%
\isastmt{lvg-axioms-def}
\phantomsection\label{st:lvgb-def}%
\isastmt{lvgb-def}
\phantomsection\label{st:lvgb-axioms-def}%
\isastmt{lvgb-axioms-def}
\phantomsection\label{st:lvg0-num}%
\isastmt{lvg0-num}
\phantomsection\label{st:lvg-num}%
\isastmt{lvg-num}
\phantomsection\label{st:lvgb-num}%
\isastmt{lvgb-num}
\phantomsection\label{st:lvgAccLaw-num}%
\isastmt{lvgAccLaw-num}
\phantomsection\label{st:lvnL-lvg}%
\isastmt{lvnL-lvg}
\phantomsection\label{st:lvnCon-lvg}%
\isastmt{lvnCon-lvg}
\phantomsection\label{st:lcd-lvg0}%
\isastmt{lcd-lvg0}
\phantomsection\label{st:lcd-lvg}%
\isastmt{lcd-lvg}
\phantomsection\label{st:lcd-lvgb}%
\isastmt{lcd-lvgb}
\phantomsection\label{st:lcd-accLaw}%
\isastmt{lcd-accLaw}
\phantomsection\label{st:sgc-acc-cnf+1}%
\isastmtLoc{sgc-acc-cnf+1}
\phantomsection\label{st:lcx-cross-iff}%
\isastmt{lcx-cross-iff}
\phantomsection\label{st:lcx-cnf-cross}%
\isastmt{lcx-cnf-cross}
\phantomsection\label{st:lcx-cnf-cross-not}%
\isastmt{lcx-cnf-cross-not}
\phantomsection\label{st:lcx-cross-pair}%
\isastmt{lcx-cross-pair}
\phantomsection\label{st:lcx-cross-pair-faithful}%
\isastmt{lcx-cross-pair-faithful}
\phantomsection\label{st:lcd-Con0}%
\isastmt{lcd-Con0}
\phantomsection\label{st:lcd-not-Con}%
\isastmt{lcd-not-Con}
\phantomsection\label{st:lcd-pair}%
\isastmt{lcd-pair}
\phantomsection\label{st:lcd-pair-faithful}%
\isastmt{lcd-pair-faithful}
\phantomsection\label{st:lcd-faithful}%
\isastmt{lcd-faithful}
\phantomsection\label{st:lcd-consistent}%
\isastmt{lcd-consistent}
\phantomsection\label{st:lcd-consistent0}%
\isastmt{lcd-consistent0}
\phantomsection\label{st:lcd-fin-lt-om}%
\isastmt{lcd-fin-lt-om}
\phantomsection\label{st:lcd-om-lt-om1}%
\isastmt{lcd-om-lt-om1}
\phantomsection\label{st:lcx-cross-pair-fin-om}%
\isastmt{lcx-cross-pair-fin-om}
\phantomsection\label{st:lcx-cross-pair-om-om1}%
\isastmt{lcx-cross-pair-om-om1}
\phantomsection\label{st:lcd-incl-le}%
\isastmt{lcd-incl-le}
\phantomsection\label{st:lcd-fire-om1}%
\isastmt{lcd-fire-om1}
\phantomsection\label{st:lcd-om-no-bnd}%
\isastmt{lcd-om-no-bnd}
\phantomsection\label{st:lcd-om-neg-bnd}%
\isastmt{lcd-om-neg-bnd}
\phantomsection\label{st:lcd-SinB-B}%
\isastmt{lcd-SinB-B}
\phantomsection\label{st:lcd-SoutB-B}%
\isastmt{lcd-SoutB-B}
\phantomsection\label{st:lcd-two-noncode}%
\isastmt{lcd-two-noncode}
\phantomsection\label{st:lcd-two-nothing-below}%
\isastmt{lcd-two-nothing-below}
\phantomsection\label{st:lnp-inv-1om}%
\isastmt{lnp-inv-1om}
\phantomsection\label{st:lcd-tab}%
\isastmt{lcd-tab}
\phantomsection\label{st:sri-cnf-ordv}%
\isastmt{sri-cnf-ordv}
\phantomsection\label{st:sri-cnf-lt-zero}%
\isastmt{sri-cnf-lt-zero}
\phantomsection\label{st:sri-cnf-lt-irrefl}%
\isastmt{sri-cnf-lt-irrefl}
\phantomsection\label{st:lcd-incl-om-om1}%
\isastmt{lcd-incl-om-om1}
\phantomsection\label{st:lcx-cross}%
\isastmt{lcx-cross}
\phantomsection\label{st:lcx-cross+1}%
\isastmtLoc{lcx-cross+1}
\phantomsection\label{st:lcx-Con}%
\isastmt{lcx-Con}
\phantomsection\label{st:lcx-Con+1}%
\isastmtLoc{lcx-Con+1}
\phantomsection\label{st:lcx-cross-not}%
\isastmt{lcx-cross-not}
\phantomsection\label{st:lcx-cross-not+1}%
\isastmtLoc{lcx-cross-not+1}
\phantomsection\label{st:lcx-incl}%
\isastmt{lcx-incl}
\phantomsection\label{st:lcx-incl+1}%
\isastmtLoc{lcx-incl+1}
\phantomsection\label{st:lcx-incl-NI}%
\isastmt{lcx-incl-NI}
\phantomsection\label{st:lcx-incl-NI+1}%
\isastmtLoc{lcx-incl-NI+1}
\phantomsection\label{st:lcx-cnf-NI}%
\isastmt{lcx-cnf-NI}
\phantomsection\label{st:lbm-skelg}%
\isastmt{lbm-skelg}
\phantomsection\label{st:lbm-skelg+1}%
\isastmtLoc{lbm-skelg+1}
\phantomsection\label{st:lvg-incl-le}%
\isastmt{lvg-incl-le}
\phantomsection\label{st:lvg-incl-le+1}%
\isastmtLoc{lvg-incl-le+1}
\phantomsection\label{st:lbm-SinB-Bg}%
\isastmt{lbm-SinB-Bg}
\phantomsection\label{st:lbm-SinB-Bg+1}%
\isastmtLoc{lbm-SinB-Bg+1}
\phantomsection\label{st:lbm-SoutB-Bg}%
\isastmt{lbm-SoutB-Bg}
\phantomsection\label{st:lbm-SoutB-Bg+1}%
\isastmtLoc{lbm-SoutB-Bg+1}
\phantomsection\label{st:tc0-tc-def}%
\isastmt{tc0-tc-def}
\phantomsection\label{st:tc0-W-def}%
\isastmt{tc0-W-def}
\phantomsection\label{st:tc0-cS-def}%
\isastmt{tc0-cS-def}
\phantomsection\label{st:lvgAnte-def}%
\isastmt{lvgAnte-def}
\phantomsection\label{st:tc0-tin-cxc}%
\isastmt{tc0-tin-cxc}
\phantomsection\label{st:tcm-mem}%
\isastmt{tcm-mem}
\phantomsection\label{st:tcm-mem+1}%
\isastmtLoc{tcm-mem+1}
\phantomsection\label{st:tcm-mem-num}%
\isastmt{tcm-mem-num}
\phantomsection\label{st:tcm-mem-cnf}%
\isastmt{tcm-mem-cnf}
\phantomsection\label{st:tcm-mem-om}%
\isastmt{tcm-mem-om}
\phantomsection\label{st:tcm-mem-fin-om}%
\isastmt{tcm-mem-fin-om}
\phantomsection\label{st:tcm-mem-om-om1}%
\isastmt{tcm-mem-om-om1}
\phantomsection\label{st:tc0-Set-def}%
\isastmt{tc0-Set-def}
\phantomsection\label{st:tc0-Phi0-def}%
\isastmt{tc0-Phi0-def}
\phantomsection\label{st:tc0-B-def}%
\isastmt{tc0-B-def}
\phantomsection\label{st:tc0-M-def}%
\isastmt{tc0-M-def}
\phantomsection\label{st:tc0-bot-def}%
\isastmt{tc0-bot-def}
\phantomsection\label{st:tc0-y2-def}%
\isastmt{tc0-y2-def}
\phantomsection\label{st:tcs-mem-all}%
\isastmt{tcs-mem-all}
\phantomsection\label{st:tcs-mem-all+1}%
\isastmtLoc{tcs-mem-all+1}
\phantomsection\label{st:tcs-mem-all-om}%
\isastmt{tcs-mem-all-om}
\phantomsection\label{st:tcs-mem-allG}%
\isastmt{tcs-mem-allG}
\phantomsection\label{st:tcs-mem-allG+1}%
\isastmtLoc{tcs-mem-allG+1}
\phantomsection\label{st:tcs-mem-all-omV}%
\isastmt{tcs-mem-all-omV}
\phantomsection\label{st:tcs-noncode-lt-om}%
\isastmt{tcs-noncode-lt-om}
\phantomsection\label{st:tc0-V-laneg}%
\isastmt{tc0-V-laneg}
\phantomsection\label{st:tc0-V-laneg+1}%
\isastmtLoc{tc0-V-laneg+1}
\phantomsection\label{st:tc0-V-foundg}%
\isastmt{tc0-V-foundg}
\phantomsection\label{st:tc0-V-foundg+1}%
\isastmtLoc{tc0-V-foundg+1}
\phantomsection\label{st:tcs-self-bot}%
\isastmt{tcs-self-bot}
\phantomsection\label{st:tcs-self-bot+1}%
\isastmtLoc{tcs-self-bot+1}
\phantomsection\label{st:tc0-V-lane}%
\isastmt{tc0-V-lane}
\phantomsection\label{st:tc0-V-found}%
\isastmt{tc0-V-found}
\phantomsection\label{st:tcs-set-cnf}%
\isastmt{tcs-set-cnf}
\phantomsection\label{st:tcs-set-om}%
\isastmt{tcs-set-om}
\phantomsection\label{st:tcs-set-om1}%
\isastmt{tcs-set-om1}
\phantomsection\label{st:tcs-found-om}%
\isastmt{tcs-found-om}
\phantomsection\label{st:tcs-y2-not-set-cnf}%
\isastmt{tcs-y2-not-set-cnf}
\phantomsection\label{st:tcs-y2-underiv}%
\isastmt{tcs-y2-underiv}
\phantomsection\label{st:tcs-down}%
\isastmt{tcs-down}
\phantomsection\label{st:tcs-down+1}%
\isastmtLoc{tcs-down+1}
\phantomsection\label{st:tcs-down-num}%
\isastmt{tcs-down-num}
\phantomsection\label{st:tcs-down-cnf}%
\isastmt{tcs-down-cnf}
\phantomsection\label{st:tcs-down-fin-om}%
\isastmt{tcs-down-fin-om}
\phantomsection\label{st:tcs-down-om-om1}%
\isastmt{tcs-down-om-om1}
\phantomsection\label{st:tc0-tout-setg}%
\isastmt{tc0-tout-setg}
\phantomsection\label{st:tc0-tout-setg+1}%
\isastmtLoc{tc0-tout-setg+1}

\paragraph{\S\ref{sec:decided}: decided antecedents.}\leavevmode\par
\phantomsection\label{st:sdt-decided-def}%
\isastmt{sdt-decided-def}
\phantomsection\label{st:sdt-decidedW-def}%
\isastmt{sdt-decidedW-def}
\phantomsection\label{st:sdt-tab-axioms-def}%
\isastmt{sdt-tab-axioms-def}
\phantomsection\label{st:sdt-gfixRI}%
\isastmt{sdt-gfixRI}
\phantomsection\label{st:sdt-hostR-incl-full+1}%
\isastmtLoc{sdt-hostR-incl-full+1}
\phantomsection\label{st:sdt-iga-eqR}%
\isastmt{sdt-iga-eqR}
\phantomsection\label{st:sdt-iga-eqRW}%
\isastmt{sdt-iga-eqRW}
\phantomsection\label{st:sdt-embedR-iga-langW}%
\isastmt{sdt-embedR-iga-langW}
\phantomsection\label{st:sdt-iga-incl-tabR}%
\isastmt{sdt-iga-incl-tabR}
\phantomsection\label{st:sdt-vacc-table-not-decided}%
\isastmt{sdt-vacc-table-not-decided}
\phantomsection\label{st:sdt-vacc-table-not-decidedW-sep}%
\isastmt{sdt-vacc-table-not-decidedW-sep}
\phantomsection\label{st:sdt-c3-table-not-decided}%
\isastmt{sdt-c3-table-not-decided}
\phantomsection\label{st:sdt-c3-table-not-decidedW}%
\isastmt{sdt-c3-table-not-decidedW}
\phantomsection\label{st:sdt-not-decided-of-sep}%
\isastmt{sdt-not-decided-of-sep}
\phantomsection\label{st:sdt-T1R-WF}%
\isastmt{sdt-T1R-WF}
\phantomsection\label{st:sdt-separationR}%
\isastmt{sdt-separationR}
\phantomsection\label{st:sdt-c3R-ConIGA}%
\isastmt{sdt-c3R-ConIGA}
\phantomsection\label{st:sdt-separationC3R}%
\isastmt{sdt-separationC3R}
\phantomsection\label{st:sdt-T1R-eq-giv}%
\isastmt{sdt-T1R-eq-giv}
\phantomsection\label{st:sdt-c3R-itb}%
\isastmt{sdt-c3R-itb}
\phantomsection\label{st:sds-satA}%
\isastmt{sds-satA}
\phantomsection\label{st:sds-satS-def}%
\isastmt{sds-satS-def}
\phantomsection\label{st:sds-N}%
\isastmt{sds-N}
\phantomsection\label{st:sds-usub-def}%
\isastmt{sds-usub-def}
\phantomsection\label{st:sds-derives-def}%
\isastmt{sds-derives-def}
\phantomsection\label{st:sds-derivesR-def}%
\isastmt{sds-derivesR-def}
\phantomsection\label{st:sds-iga-eq}%
\isastmt{sds-iga-eq}
\phantomsection\label{st:sds-sat-iga}%
\isastmt{sds-sat-iga}
\phantomsection\label{st:sds-localize}%
\isastmt{sds-localize}
\phantomsection\label{st:sds-tiny-iga-eq}%
\isastmt{sds-tiny-iga-eq}
\phantomsection\label{st:sds-pred-iga-eq}%
\isastmt{sds-pred-iga-eq}
\phantomsection\label{st:sds-pred-iga-eqRW}%
\isastmt{sds-pred-iga-eqRW}
\phantomsection\label{st:sds-pred-ctl}%
\isastmt{sds-pred-ctl}
\phantomsection\label{st:sdt-decidedW-of-decided}%
\isastmt{sdt-decidedW-of-decided}
\phantomsection\label{st:sds-pred-tab}%
\isastmt{sds-pred-tab}
\phantomsection\label{st:sdt-tab-vacc}%
\isastmt{sdt-tab-vacc}
\phantomsection\label{st:sdt-tab-c3}%
\isastmt{sdt-tab-c3}
\phantomsection\label{st:sds-pred-decided-iga}%
\isastmt{sds-pred-decided-iga}
\phantomsection\label{st:sdt-vacc-not-decided}%
\isastmt{sdt-vacc-not-decided}
\phantomsection\label{st:sdt-tab-tiny}%
\isastmt{sdt-tab-tiny}
\phantomsection\label{st:sdt-tiny-decided-iga}%
\isastmt{sdt-tiny-decided-iga}

\paragraph{\S\ref{sec:compare}: sentences and bridge theorems of the comparison section.}\leavevmode\par
\phantomsection\label{st:veb-denote}%
\isastmt{veb-denote}
\phantomsection\label{st:vpc-lt}%
\isastmt{vpc-lt}
\phantomsection\label{st:vpc-nf}%
\isastmt{vpc-nf}
\phantomsection\label{st:vpc-mk}%
\isastmt{vpc-mk}
\phantomsection\label{st:vpc-sum}%
\isastmt{vpc-sum}
\phantomsection\label{st:vpc-tr-def}%
\isastmt{vpc-tr-def}
\phantomsection\label{st:vpc-probe}%
\isastmt{vpc-probe}
\phantomsection\label{st:vpc-phi-cmp}%
\isastmt{vpc-phi-cmp}
\phantomsection\label{st:vpc-lt-tr}%
\isastmt{vpc-lt-tr}
\phantomsection\label{st:vpc-valid-iff-nf}%
\isastmt{vpc-valid-iff-nf}
\phantomsection\label{st:vpc-tr-bij}%
\isastmt{vpc-tr-bij}
\phantomsection\label{st:otw-bridge-k}%
\isastmt{otw-bridge-k}
\phantomsection\label{st:otw-bridge-omega}%
\isastmt{otw-bridge-omega}
\phantomsection\label{st:sgc-B87-lit-otk}%
\isastmt{sgc-B87-lit-otk}
\phantomsection\label{st:sgc-B87-lit-univ}%
\isastmt{sgc-B87-lit-univ}
\phantomsection\label{st:sgcUni-def}%
\isastmt{sgcUni-def}
\phantomsection\label{st:sgc-B87-uni}%
\isastmt{sgc-B87-uni}
\phantomsection\label{st:sgc-B87-uni-union}%
\isastmt{sgc-B87-uni-union}
\phantomsection\label{st:scl-B87-uni}%
\isastmt{scl-B87-uni}
\phantomsection\label{st:sgcWLit-def}%
\isastmt{sgcWLit-def}
\phantomsection\label{st:sgcw-lit-of-accT}%
\isastmt{sgcw-lit-of-accT}
\phantomsection\label{st:sgcw-B87W}%
\isastmt{sgcw-B87W}
\phantomsection\label{st:sgc-GTI-of-WF}%
\isastmt{sgc-GTI-of-WF}
\phantomsection\label{st:sgc-ConOf-of-gentzen}%
\isastmt{sgc-ConOf-of-gentzen}
\phantomsection\label{st:sgv-T1-wf-vOp}%
\isastmt{sgv-T1-wf-vOp}
\phantomsection\label{st:sgq-ordv}%
\isastmt{sgq-ordv}
\phantomsection\label{st:sgc-ConRGA-of-gentzen}%
\isastmt{sgc-ConRGA-of-gentzen}
\phantomsection\label{st:sgc-B87-T}%
\isastmt{sgc-B87-T}
\phantomsection\label{st:otw-row-otk}%
\isastmt{otw-row-otk}
\phantomsection\label{st:otw-row-omega}%
\isastmt{otw-row-omega}
\phantomsection\label{st:otw-seg-cnk}%
\isastmt{otw-seg-cnk}
\phantomsection\label{st:ot-rd-iso}%
\isastmt{ot-rd-iso}

\paragraph{\S\ref{sec:table} and Appendix~\ref{app:ctable}: the consolidated table.}\leavevmode\par
\phantomsection\label{st:sc-E-def}%
\isastmt{sc-E-def}
\phantomsection\label{st:sc-ar-def}%
\isastmt{sc-ar-def}
\phantomsection\label{st:sc-rk-def}%
\isastmt{sc-rk-def}
\phantomsection\label{st:sc-ante-def}%
\isastmt{sc-ante-def}
\phantomsection\label{st:sc-A0-def}%
\isastmt{sc-A0-def}
\phantomsection\label{st:sc-P0-def}%
\isastmt{sc-P0-def}
\phantomsection\label{st:sc-tab}%
\isastmt{sc-tab}
\phantomsection\label{st:sc-sound}%
\isastmt{sc-sound}
\phantomsection\label{st:sc-consistent}%
\isastmt{sc-consistent}
\phantomsection\label{st:sc-extension}%
\isastmt{sc-extension}
\phantomsection\label{st:scl-WF-gamma0}%
\isastmt{scl-WF-gamma0}
\phantomsection\label{st:scl-WF-bh}%
\isastmt{scl-WF-bh}
\phantomsection\label{st:scl-WF-otk}%
\isastmt{scl-WF-otk}
\phantomsection\label{st:scl-WF-omega-P0}%
\isastmt{scl-WF-omega-P0}
\phantomsection\label{st:scc-ConIGA}%
\isastmt{scc-ConIGA}
\phantomsection\label{st:scc-separation}%
\isastmt{scc-separation}
\phantomsection\label{st:scq-acc-all}%
\isastmt{scq-acc-all}
\phantomsection\label{st:n2pr-sc-good}%
\isastmt{n2pr-sc-good}

\paragraph{\S\ref{sec:tables} and \S\ref{sec:indrule}: the parity table and the induction-rule control.}\leavevmode\par
\phantomsection\label{st:sgst-body-def}%
\isastmt{sgst-body-def}
\phantomsection\label{st:sgst-ante-def}%
\isastmt{sgst-ante-def}
\phantomsection\label{st:sgst-tab}%
\isastmt{sgst-tab}
\phantomsection\label{st:sgst-gd}%
\isastmt{sgst-gd}
\phantomsection\label{st:sgst-sound}%
\isastmt{sgst-sound}
\phantomsection\label{st:sgst-sound-gfix}%
\isastmt{sgst-sound-gfix}
\phantomsection\label{st:sgst-consistent}%
\isastmt{sgst-consistent}
\phantomsection\label{st:sgst-consistent-gfix}%
\isastmt{sgst-consistent-gfix}
\phantomsection\label{st:sgst-F0-bot}%
\isastmt{sgst-F0-bot}
\phantomsection\label{st:sgst-F1}%
\isastmt{sgst-F1}
\phantomsection\label{st:sgst-not-from-F1-gfix}%
\isastmt{sgst-not-from-F1-gfix}
\phantomsection\label{st:sgst-not-F0-gfix}%
\isastmt{sgst-not-F0-gfix}
\phantomsection\label{st:sgst-F1-noX}%
\isastmt{sgst-F1-noX}
\phantomsection\label{st:sgst-not-from-F1-noX}%
\isastmt{sgst-not-from-F1-noX}
\phantomsection\label{st:sgsi-bodyS-def}%
\isastmt{sgsi-bodyS-def}
\phantomsection\label{st:sgsi-anteS-def}%
\isastmt{sgsi-anteS-def}
\phantomsection\label{st:sgsi-S-def}%
\isastmt{sgsi-S-def}
\phantomsection\label{st:sgsi-S0-def}%
\isastmt{sgsi-S0-def}
\phantomsection\label{st:sgsi-ante-inst}%
\isastmt{sgsi-ante-inst}
\phantomsection\label{st:sgsi-indI}%
\isastmt{sgsi-indI}
\phantomsection\label{st:sgsi-indI+1}%
\isastmtLoc{sgsi-indI+1}
\phantomsection\label{st:sgsi-Xg-def}%
\isastmt{sgsi-Xg-def}
\phantomsection\label{st:sgsi-Xn-def}%
\isastmt{sgsi-Xn-def}
\phantomsection\label{st:sgsi-rows-g}%
\isastmt{sgsi-rows-g}
\phantomsection\label{st:sgsi-rows-n}%
\isastmt{sgsi-rows-n}
\phantomsection\label{st:sgsi-closure}%
\isastmt{sgsi-closure}
\phantomsection\label{st:sgsi-closure+1}%
\isastmtLoc{sgsi-closure+1}
\phantomsection\label{st:sgsi-closure0}%
\isastmt{sgsi-closure0}
\phantomsection\label{st:sgsi-closure0+1}%
\isastmtLoc{sgsi-closure0+1}
\phantomsection\label{st:sgsi-from-F1}%
\isastmt{sgsi-from-F1}
\phantomsection\label{st:sgsi-from-F1-noX}%
\isastmt{sgsi-from-F1-noX}
\phantomsection\label{st:sgsi-ext-bot}%
\isastmt{sgsi-ext-bot}
\phantomsection\label{st:sgsi-ext-bot-noX}%
\isastmt{sgsi-ext-bot-noX}
\phantomsection\label{st:sgsi-ext-bot-noE}%
\isastmt{sgsi-ext-bot-noE}
\phantomsection\label{st:sgsi-ext-bot-noE-noX}%
\isastmt{sgsi-ext-bot-noE-noX}
\phantomsection\label{st:sgsi-not-admissible-gfix}%
\isastmt{sgsi-not-admissible-gfix}
\phantomsection\label{st:sgsi-not-admissible-noX}%
\isastmt{sgsi-not-admissible-noX}
\phantomsection\label{st:sgsi-ent-differ}%
\isastmt{sgsi-ent-differ}
\phantomsection\label{st:sgsi-ent-differ-noX}%
\isastmt{sgsi-ent-differ-noX}
\phantomsection\label{st:sgsi-F-set-odd}%
\isastmt{sgsi-F-set-odd}
\phantomsection\label{st:sgsi-F-set-odd-noX}%
\isastmt{sgsi-F-set-odd-noX}
\phantomsection\label{st:sgsi-bot-iff-even}%
\isastmt{sgsi-bot-iff-even}
\phantomsection\label{st:sgsiB-def}%
\isastmt{sgsiB-def}
\phantomsection\label{st:sgsi-unfold-unique}%
\isastmt{sgsi-unfold-unique}
\phantomsection\label{st:sgsi-B-antitone}%
\isastmt{sgsi-B-antitone}
\phantomsection\label{st:sgsi-prefix-not1}%
\isastmt{sgsi-prefix-not1}
\phantomsection\label{st:sgsi-ntab}%
\isastmt{sgsi-ntab}
\phantomsection\label{st:sgsi-nconsistent}%
\isastmt{sgsi-nconsistent}
\phantomsection\label{st:sgsi-nconsistent-gfix}%
\isastmt{sgsi-nconsistent-gfix}

\paragraph{Appendix~\ref{app:hydra}: the hydra readings.}\leavevmode\par
\phantomsection\label{st:bzwUniG-def}%
\isastmt{bzwUniG-def}
\phantomsection\label{st:bzw-uniG}%
\isastmt{bzw-uniG}
\phantomsection\label{st:bzw-uniG-sc}%
\isastmt{bzw-uniG-sc}
\phantomsection\label{st:bzw-lit-of-uniG}%
\isastmt{bzw-lit-of-uniG}
\phantomsection\label{st:bzw-uniG-reading-dec}%
\isastmt{bzw-uniG-reading-dec}
\phantomsection\label{st:bzw-unguarded}%
\isastmt{bzw-unguarded}
\phantomsection\label{st:bzw-uniG-reading}%
\isastmt{bzw-uniG-reading}
\phantomsection\label{st:bzw-uniG-reading-tree}%
\isastmt{bzw-uniG-reading-tree}
\phantomsection\label{st:bzw-instance}%
\isastmt{bzw-instance}
\phantomsection\label{st:b87w-valid-terminates}%
\isastmt{b87w-valid-terminates}
\phantomsection\label{st:bzw-valid-terminates}%
\isastmt{bzw-valid-terminates}

\paragraph{Appendix~\ref{app:omitted}: the transfer between truth terms used for \cref{thm:family}.}\leavevmode\par
\phantomsection\label{st:cvg-transfer}%
\isastmt{cvg-transfer}

\paragraph{Appendix~\ref{app:pf-sound} and Appendix~\ref{app:pf-complete}: facts cited in the proofs on soundness and completeness.}\leavevmode\par
\phantomsection\label{st:sri-sound-noX}%
\isastmt{sri-sound-noX}
\phantomsection\label{st:sri-gd-ok}%
\isastmt{sri-gd-ok}
\phantomsection\label{st:sri-host-scanI}%
\isastmt{sri-host-scanI}
\phantomsection\label{st:sri-consistent}%
\isastmt{sri-consistent}
\phantomsection\label{st:sri-provable-true}%
\isastmt{sri-provable-true}
\phantomsection\label{st:sri-ir-I}%
\isastmt{sri-ir-I}

\paragraph{Appendix~\ref{app:s4-top}: facts cited in the proofs on the empty table, proof-groundedness, enumerability and the scan criterion.}\leavevmode\par
\phantomsection\label{st:sri-host-empty}%
\isastmt{sri-host-empty}
\phantomsection\label{st:sgd-tab-re}%
\isastmt{sgd-tab-re}
\phantomsection\label{st:sgd-P0-tab-rev}%
\isastmt{sgd-P0-tab-rev}
\phantomsection\label{st:cert-sem-gap}%
\isastmt{cert-sem-gap}
\phantomsection\label{st:sri-tab-lvI}%
\isastmt{sri-tab-lvI}
\phantomsection\label{st:sri-empty-derives}%
\isastmt{sri-empty-derives}
\phantomsection\label{st:sgv-gcalc}%
\isastmt{sgv-gcalc}
\phantomsection\label{st:sgv-e0-pos}%
\isastmt{sgv-e0-pos}
\phantomsection\label{st:sgv-e0-step-gi}%
\isastmt{sgv-e0-step-gi}
\phantomsection\label{st:sgv-e0-step-rev}%
\isastmt{sgv-e0-step-rev}
\phantomsection\label{st:sgf-ir-gfix}%
\isastmt{sgf-ir-gfix}
\phantomsection\label{st:sgv-iga-incl}%
\isastmt{sgv-iga-incl}
\phantomsection\label{st:sgv-gcalc-gfix}%
\isastmt{sgv-gcalc-gfix}
\phantomsection\label{st:sgv-ir-gfix-par}%
\isastmt{sgv-ir-gfix-par}
\phantomsection\label{st:sgm-n2pr-der}%
\isastmt{sgm-n2pr-der}
\phantomsection\label{st:sgm-gfix-n2pr-der}%
\isastmt{sgm-gfix-n2pr-der}
\phantomsection\label{st:sgm-der-pr}%
\isastmt{sgm-der-pr}
\phantomsection\label{st:sgm-gfix-host}%
\isastmt{sgm-gfix-host}
\phantomsection\label{st:sgm-primrec-gfix-iff}%
\isastmt{sgm-primrec-gfix-iff}
\phantomsection\label{st:sgm-gfix-entails-re}%
\isastmt{sgm-gfix-entails-re}
\phantomsection\label{st:sgm-pos-iff}%
\isastmt{sgm-pos-iff}
\phantomsection\label{st:sgm-neg-iff}%
\isastmt{sgm-neg-iff}
\phantomsection\label{st:sgm-gfix-sound}%
\isastmt{sgm-gfix-sound}
\phantomsection\label{st:sgm-gfix-ati-not-admissible}%
\isastmt{sgm-gfix-ati-not-admissible}
\phantomsection\label{st:sgm-halting-undecided-re}%
\isastmt{sgm-halting-undecided-re}
\phantomsection\label{st:sgm-no-biv-re}%
\isastmt{sgm-no-biv-re}
\phantomsection\label{st:sgm-ati-not-admissible-re}%
\isastmt{sgm-ati-not-admissible-re}
\phantomsection\label{st:sgm-ouniv-sound}%
\isastmt{sgm-ouniv-sound}
\phantomsection\label{st:sri-no-contra}%
\isastmt{sri-no-contra}
\phantomsection\label{st:gi-embed}%
\isastmt{gi-embed}

\paragraph{Appendix~\ref{app:pf-ctl}: facts cited in the proofs on the controls.}\leavevmode\par
\phantomsection\label{st:sct-host-curry}%
\isastmt{sct-host-curry}
\phantomsection\label{st:sri-ord-num}%
\isastmt{sri-ord-num}
\phantomsection\label{st:sri-tab-numI}%
\isastmt{sri-tab-numI}
\phantomsection\label{st:sca-Q-wosr}%
\isastmt{sca-Q-wosr}
\phantomsection\label{st:sca-R1}%
\isastmt{sca-R1}
\phantomsection\label{st:sca-R2}%
\isastmt{sca-R2}
\phantomsection\label{st:sca-aux-host}%
\isastmt{sca-aux-host}
\phantomsection\label{st:sca-host-yablo}%
\isastmt{sca-host-yablo}
\phantomsection\label{st:sgst-lt01}%
\isastmt{sgst-lt01}
\phantomsection\label{st:sgsi-host-g}%
\isastmt{sgsi-host-g}
\phantomsection\label{st:sgsi-host-n}%
\isastmt{sgsi-host-n}
\phantomsection\label{st:sgsi-rows-differ}%
\isastmt{sgsi-rows-differ}
\phantomsection\label{st:sgsi-rows-differ-noX}%
\isastmt{sgsi-rows-differ-noX}
\phantomsection\label{st:sgsi-F-iff-odd-noX}%
\isastmt{sgsi-F-iff-odd-noX}
\phantomsection\label{st:sgsi-bot-iff-even-noX}%
\isastmt{sgsi-bot-iff-even-noX}
\phantomsection\label{st:sgsi-odd-F}%
\isastmt{sgsi-odd-F}
\phantomsection\label{st:sgsi-even-bot}%
\isastmt{sgsi-even-bot}
\phantomsection\label{st:sgsi-dich-noX}%
\isastmt{sgsi-dich-noX}
\phantomsection\label{st:sgsi-lt-suc}%
\isastmt{sgsi-lt-suc}
\phantomsection\label{st:sgsi-nante-def}%
\isastmt{sgsi-nante-def}
\phantomsection\label{st:sgsi-ngd}%
\isastmt{sgsi-ngd}
\phantomsection\label{st:sgsi-nsound}%
\isastmt{sgsi-nsound}
\phantomsection\label{st:sgsi-nsound-gfix}%
\isastmt{sgsi-nsound-gfix}
\phantomsection\label{st:sca-R1-host}%
\isastmt{sca-R1-host}
\phantomsection\label{st:sca-R2-host}%
\isastmt{sca-R2-host}
\phantomsection\label{st:sri-ir-E}%
\isastmt{sri-ir-E}
\phantomsection\label{st:sca-Ypos}%
\isastmt{sca-Ypos}
\phantomsection\label{st:sca-host-bot}%
\isastmt{sca-host-bot}
\phantomsection\label{st:sgst-A0}%
\isastmt{sgst-A0}
\phantomsection\label{st:sgst-E0}%
\isastmt{sgst-E0}
\phantomsection\label{st:sgst-I1}%
\isastmt{sgst-I1}
\phantomsection\label{st:sgsi-I-suc}%
\isastmt{sgsi-I-suc}
\phantomsection\label{st:sgsi-A-suc}%
\isastmt{sgsi-A-suc}
\phantomsection\label{st:sgsi-excl}%
\isastmt{sgsi-excl}
\phantomsection\label{st:sgsi-par-gen}%
\isastmt{sgsi-par-gen}
\phantomsection\label{st:sgsi-iff-gen}%
\isastmt{sgsi-iff-gen}
\phantomsection\label{st:sgsi-from-F1-gen}%
\isastmt{sgsi-from-F1-gen}
\phantomsection\label{st:sgsi-ext-bot-gen}%
\isastmt{sgsi-ext-bot-gen}
\phantomsection\label{st:sgsi-F0-bot-row}%
\isastmt{sgsi-F0-bot-row}
\phantomsection\label{st:sgsi-I1-row}%
\isastmt{sgsi-I1-row}
\phantomsection\label{st:sgsi-ext-bot-noE-gen}%
\isastmt{sgsi-ext-bot-noE-gen}
\phantomsection\label{st:sgsi-not-admissible-gen}%
\isastmt{sgsi-not-admissible-gen}
\phantomsection\label{st:sgsiB-0}%
\isastmt{sgsiB-0}
\phantomsection\label{st:sgsiB-Suc}%
\isastmt{sgsiB-Suc}

\paragraph{Appendix~\ref{app:kit-top}: facts cited in the proofs on the derived rules and the worked example.}\leavevmode\par
\phantomsection\label{st:sgf-acc-pos}%
\isastmt{sgf-acc-pos}
\phantomsection\label{st:sgf-acc-W-num}%
\isastmt{sgf-acc-W-num}
\phantomsection\label{st:sgf-acc-W-any}%
\isastmt{sgf-acc-W-any}
\phantomsection\label{st:sgr-pW-iff-acc}%
\isastmt{sgr-pW-iff-acc}
\phantomsection\label{st:sgr-pacc-all}%
\isastmt{sgr-pacc-all}
\phantomsection\label{st:sgv-acc-intro}%
\isastmt{sgv-acc-intro}
\phantomsection\label{st:sgv-TI}%
\isastmt{sgv-TI}
\phantomsection\label{st:sgv-g-IH}%
\isastmt{sgv-g-IH}
\phantomsection\label{st:sgfpred-consistent}%
\isastmt{sgfpred-consistent}
\phantomsection\label{st:sgfpred-W-true}%
\isastmt{sgfpred-W-true}

\paragraph{Appendix~\ref{app:veb}: facts cited in the proofs on the Veblen theorem.}\leavevmode\par
\phantomsection\label{st:sgv-LgenR}%
\isastmt{sgv-LgenR}
\phantomsection\label{st:sgv-TI-R}%
\isastmt{sgv-TI-R}
\phantomsection\label{st:sgv-WF-gamma0-of-RCacc}%
\isastmt{sgv-WF-gamma0-of-RCacc}
\phantomsection\label{st:sgv-RCacc-of-accbiv}%
\isastmt{sgv-RCacc-of-accbiv}
\phantomsection\label{st:g-WF-gamma0-of-accbiv}%
\isastmt{g-WF-gamma0-of-accbiv}
\phantomsection\label{st:g-accbiv-of-WF-gamma0}%
\isastmt{g-accbiv-of-WF-gamma0}
\phantomsection\label{st:vk-RCall-main}%
\isastmt{vk-RCall-main}
\phantomsection\label{st:sgv-gi-not-RCacc}%
\isastmt{sgv-gi-not-RCacc}
\phantomsection\label{st:gi-WF-gamma0-of-bivalence}%
\isastmt{gi-WF-gamma0-of-bivalence}
\phantomsection\label{st:gi-not-AccBiv}%
\isastmt{gi-not-AccBiv}
\phantomsection\label{st:gi-not-WF-above-pw}%
\isastmt{gi-not-WF-above-pw}
\phantomsection\label{st:gi-stage-sound-below-pw}%
\isastmt{gi-stage-sound-below-pw}
\phantomsection\label{st:sgv-RCall-main}%
\isastmt{sgv-RCall-main}
\phantomsection\label{st:sgv-RC-of-acc}%
\isastmt{sgv-RC-of-acc}
\phantomsection\label{st:sgv-accbiv-R}%
\isastmt{sgv-accbiv-R}
\phantomsection\label{st:sgv-lgen-hyp-holds}%
\isastmt{sgv-lgen-hyp-holds}
\phantomsection\label{st:giv-WF-gamma0}%
\isastmt{giv-WF-gamma0}
\phantomsection\label{st:giv-WF-gamma0-price}%
\isastmt{giv-WF-gamma0-price}
\phantomsection\label{st:omvS-all-inst}%
\isastmt{omvS-all-inst}
\phantomsection\label{st:omvS-guard-or}%
\isastmt{omvS-guard-or}
\phantomsection\label{st:acc-stage-ge}%
\isastmt{acc-stage-ge}

\paragraph{Appendix~\ref{app:dec}: facts cited in the proofs on decided antecedents.}\leavevmode\par
\phantomsection\label{st:sdt-I-tr}%
\isastmt{sdt-I-tr}
\phantomsection\label{st:sdt-E-tr}%
\isastmt{sdt-E-tr}
\phantomsection\label{st:sdt-tr-posR}%
\isastmt{sdt-tr-posR}
\phantomsection\label{st:sdt-host-into}%
\isastmt{sdt-host-into}
\phantomsection\label{st:sdt-embed}%
\isastmt{sdt-embed}
\phantomsection\label{st:sdt-embedR}%
\isastmt{sdt-embedR}
\phantomsection\label{st:sdt-embedR-langW}%
\isastmt{sdt-embedR-langW}
\phantomsection\label{st:sdt-hostG}%
\isastmt{sdt-hostG}
\phantomsection\label{st:sdt-not-decidedW-of-sep}%
\isastmt{sdt-not-decidedW-of-sep}
\phantomsection\label{st:sdq-T1-decW}%
\isastmt{sdq-T1-decW}
\phantomsection\label{st:sdq-c3-decW}%
\isastmt{sdq-c3-decW}
\phantomsection\label{st:sdt-T1R}%
\isastmt{sdt-T1R}
\phantomsection\label{st:sdt-c3R}%
\isastmt{sdt-c3R}
\phantomsection\label{st:sds-pred-localize}%
\isastmt{sds-pred-localize}
\phantomsection\label{st:sdt-dec-vacc-AccBiv}%
\isastmt{sdt-dec-vacc-AccBiv}
\phantomsection\label{st:sdq-acc-B}%
\isastmt{sdq-acc-B}
\phantomsection\label{st:sds-into}%
\isastmt{sds-into}
\phantomsection\label{st:sds-langW}%
\isastmt{sds-langW}
\phantomsection\label{st:sds-iga-incl}%
\isastmt{sds-iga-incl}
\phantomsection\label{st:sds-entR-gcalc-gfix}%
\isastmt{sds-entR-gcalc-gfix}
\phantomsection\label{st:sds-full-split}%
\isastmt{sds-full-split}
\phantomsection\label{st:sds-full-list}%
\isastmt{sds-full-list}
\phantomsection\label{st:sds-valid-of-R}%
\isastmt{sds-valid-of-R}
\phantomsection\label{st:sds-localizeW}%
\isastmt{sds-localizeW}
\phantomsection\label{st:sds-pex-ctl}%
\isastmt{sds-pex-ctl}

\paragraph{Appendix~\ref{app:tr-conIGA}: facts cited in the proofs on \iga's consistency sentence at the truth-constant table.}\leavevmode\par
\phantomsection\label{st:c3-fold}%
\isastmt{c3-fold}
\phantomsection\label{st:c3-ConIGA-of-fold}%
\isastmt{c3-ConIGA-of-fold}
\phantomsection\label{st:c3-snd-table}%
\isastmt{c3-snd-table}
\phantomsection\label{st:c3-nest}%
\isastmt{c3-nest}
\phantomsection\label{st:c3-nd-root}%
\isastmt{c3-nd-root}
\phantomsection\label{st:c3-root-step}%
\isastmt{c3-root-step}
\phantomsection\label{st:c3-nd-intro}%
\isastmt{c3-nd-intro}
\phantomsection\label{st:c3-nd-use}%
\isastmt{c3-nd-use}
\phantomsection\label{st:c3-nd-cite}%
\isastmt{c3-nd-cite}
\phantomsection\label{st:c3-det}%
\isastmt{c3-det}
\phantomsection\label{st:c3-D-det}%
\isastmt{c3-D-det}
\phantomsection\label{st:c3-H-fwd}%
\isastmt{c3-H-fwd}
\phantomsection\label{st:c3-H-bwd}%
\isastmt{c3-H-bwd}
\phantomsection\label{st:c3-hb-all}%
\isastmt{c3-hb-all}
\phantomsection\label{st:c3-C-swap}%
\isastmt{c3-C-swap}
\phantomsection\label{st:c3-app-swap}%
\isastmt{c3-app-swap}
\phantomsection\label{st:c3-nd-pad}%
\isastmt{c3-nd-pad}
\phantomsection\label{st:c3-ct-I}%
\isastmt{c3-ct-I}
\phantomsection\label{st:c3-snd-of-R}%
\isastmt{c3-snd-of-R}
\phantomsection\label{st:c3-snd-of-RP}%
\isastmt{c3-snd-of-RP}
\phantomsection\label{st:c3-tr-ind}%
\isastmt{c3-tr-ind}
\phantomsection\label{st:c3-T-gen}%
\isastmt{c3-T-gen}
\phantomsection\label{st:c3-GAP-I}%
\isastmt{c3-GAP-I}
\phantomsection\label{st:c3-arm-clo}%
\isastmt{c3-arm-clo}
\phantomsection\label{st:c3-clo-E}%
\isastmt{c3-clo-E}
\phantomsection\label{st:c3-gfix-arm}%
\isastmt{c3-gfix-arm}
\phantomsection\label{st:c3-snd-gfix}%
\isastmt{c3-snd-gfix}
\phantomsection\label{st:c3-snd-allI}%
\isastmt{c3-snd-allI}
\phantomsection\label{st:c3-natInd-stage}%
\isastmt{c3-natInd-stage}
\phantomsection\label{st:c3-cut-list}%
\isastmt{c3-cut-list}
\phantomsection\label{st:c3-viaL}%
\isastmt{c3-viaL}
\phantomsection\label{st:c3-viaG}%
\isastmt{c3-viaG}
\phantomsection\label{st:c3-T}%
\isastmt{c3-T}
\phantomsection\label{st:c3-tab}%
\isastmt{c3-tab}
\phantomsection\label{st:c3-inst-ConIGA}%
\isastmt{c3-inst-ConIGA}
\phantomsection\label{st:iChkI-faithful}%
\isastmt{iChkI-faithful}
\phantomsection\label{st:tblShift-hostLg}%
\isastmt{tblShift-hostLg}
\phantomsection\label{st:hostL-drv}%
\isastmt{hostL-drv}
\phantomsection\label{st:fcw-tblWG-IGA}%
\isastmt{fcw-tblWG-IGA}
\phantomsection\label{st:G-cut1M-chk}%
\isastmt{G-cut1M-chk}
\phantomsection\label{st:G-goedelE-chk}%
\isastmt{G-goedelE-chk}
\phantomsection\label{st:chkG-iChkD-d3SigmaAt}%
\isastmt{chkG-iChkD-d3SigmaAt}
\phantomsection\label{st:chkG-iChkD-proves-sf}%
\isastmt{chkG-iChkD-proves-sf}
\phantomsection\label{st:c3x-hostLg-faithful}%
\isastmt{c3x-hostLg-faithful}
\phantomsection\label{st:c3x-hostLg-fires-iff}%
\isastmt{c3x-hostLg-fires-iff}
\phantomsection\label{st:c3x-hostLg-LX}%
\isastmt{c3x-hostLg-LX}
\phantomsection\label{st:c3x-hostLx-faithful}%
\isastmt{c3x-hostLx-faithful}
\phantomsection\label{st:hg2-host-g2t}%
\isastmt{hg2-host-g2t}
\phantomsection\label{st:hg2-goedel2-internal-host}%
\isastmt{hg2-goedel2-internal-host}
\phantomsection\label{st:hg2-goedel2-sentence-host}%
\isastmt{hg2-goedel2-sentence-host}
\phantomsection\label{st:c3x-gfixH-GX}%
\isastmt{c3x-gfixH-GX}
\phantomsection\label{st:hg2-filt-strip}%
\isastmt{hg2-filt-strip}
\phantomsection\label{st:hg2-filt-le}%
\isastmt{hg2-filt-le}
\phantomsection\label{st:hg2-filt-empty}%
\isastmt{hg2-filt-empty}
\phantomsection\label{st:hg2-filt-prf}%
\isastmt{hg2-filt-prf}
\phantomsection\label{st:hg2-filter-strip}%
\isastmt{hg2-filter-strip}
\phantomsection\label{st:hg2-syn}%
\isastmt{hg2-syn}
\phantomsection\label{st:hg2-acc}%
\isastmt{hg2-acc}
\phantomsection\label{st:hg2-ent-axioms}%
\isastmt{hg2-ent-axioms}
\phantomsection\label{st:hg2-chk-cut1M}%
\isastmt{hg2-chk-cut1M}
\phantomsection\label{st:hg2-chk-d3}%
\isastmt{hg2-chk-d3}
\phantomsection\label{st:hg2-chk-goedelE}%
\isastmt{hg2-chk-goedelE}
\phantomsection\label{st:hg2-chk-proves-sf}%
\isastmt{hg2-chk-proves-sf}
\phantomsection\label{st:hg2-chk-dec}%
\isastmt{hg2-chk-dec}
\phantomsection\label{st:goedel2-textbook}%
\isastmt{goedel2-textbook}
\phantomsection\label{st:goedel1}%
\isastmt{goedel1}
\phantomsection\label{st:goedelGT-refutes}%
\isastmt{goedelGT-refutes}
\phantomsection\label{st:not-goedelGT-not-con-ent}%
\isastmt{not-goedelGT-not-con-ent}
\phantomsection\label{st:goedelGT-under-ConT-textbook}%
\isastmt{goedelGT-under-ConT-textbook}
\phantomsection\label{st:ent-necT}%
\isastmt{ent-necT}
\phantomsection\label{st:D3-entT}%
\isastmt{D3-entT}
\phantomsection\label{st:D3G-entT}%
\isastmt{D3G-entT}
\phantomsection\label{st:expl-entT}%
\isastmt{expl-entT}
\phantomsection\label{st:goedelST-eq}%
\isastmt{goedelST-eq}
\phantomsection\label{st:goedelT-diag-ent}%
\isastmt{goedelT-diag-ent}
\phantomsection\label{st:goedelT-diag-neg-ent}%
\isastmt{goedelT-diag-neg-ent}
\phantomsection\label{st:iPrcT-dec}%
\isastmt{iPrcT-dec}
\phantomsection\label{st:iPrcT-transfer}%
\isastmt{iPrcT-transfer}
\phantomsection\label{st:iPrcT-transfer2}%
\isastmt{iPrcT-transfer2}
\phantomsection\label{st:ConT-def}%
\isastmt{ConT-def}
\phantomsection\label{st:sigma-contrapos}%
\isastmt{sigma-contrapos}
\phantomsection\label{st:c3x-fkU-of-fk0}%
\isastmt{c3x-fkU-of-fk0}

\paragraph{Appendix~\ref{app:fam-family}: facts cited in the proofs on the family of tables and the union table.}\leavevmode\par
\phantomsection\label{st:stw-fk0}%
\isastmt{stw-fk0}
\phantomsection\label{st:stw-fkU}%
\isastmt{stw-fkU}
\phantomsection\label{st:stw-host}%
\isastmt{stw-host}
\phantomsection\label{st:stw-trcC-top}%
\isastmt{stw-trcC-top}
\phantomsection\label{st:stw-trcCG-top}%
\isastmt{stw-trcCG-top}
\phantomsection\label{st:stw-tab-lv}%
\isastmt{stw-tab-lv}
\phantomsection\label{st:stw-tab-re}%
\isastmt{stw-tab-re}
\phantomsection\label{st:stw-ConL-faithful}%
\isastmt{stw-ConL-faithful}
\phantomsection\label{st:stw-consistent-via-ConL}%
\isastmt{stw-consistent-via-ConL}
\phantomsection\label{st:stw-host-0-eq}%
\isastmt{stw-host-0-eq}
\phantomsection\label{st:stw-incl-tab}%
\isastmt{stw-incl-tab}
\phantomsection\label{st:stu-incl-tab}%
\isastmt{stu-incl-tab}
\phantomsection\label{st:stu-acc-scan}%
\isastmt{stu-acc-scan}
\phantomsection\label{st:stw-T-ok}%
\isastmt{stw-T-ok}
\phantomsection\label{st:stw-T-wftx}%
\isastmt{stw-T-wftx}
\phantomsection\label{st:stw-dist}%
\isastmt{stw-dist}
\phantomsection\label{st:stw-S-k}%
\isastmt{stw-S-k}
\phantomsection\label{st:c3x-AUg-acc}%
\isastmt{c3x-AUg-acc}
\phantomsection\label{st:c3x-AUHg-acc}%
\isastmt{c3x-AUHg-acc}
\phantomsection\label{st:c3xTr-Nil}%
\isastmt{c3xTr-Nil}
\phantomsection\label{st:cvg-motive}%
\isastmt{cvg-motive}
\phantomsection\label{st:cvg-closure}%
\isastmt{cvg-closure}
\phantomsection\label{st:cvg-cnvG-finS}%
\isastmt{cvg-cnvG-finS}
\phantomsection\label{st:c3x-pair-sub}%
\isastmt{c3x-pair-sub}
\phantomsection\label{st:c3x-ConL-gen}%
\isastmt{c3x-ConL-gen}
\phantomsection\label{st:c3x-snd-hostL}%
\isastmt{c3x-snd-hostL}
\phantomsection\label{st:c3x-snd-hostLI}%
\isastmt{c3x-snd-hostLI}
\phantomsection\label{st:c3x-snd-sriI}%
\isastmt{c3x-snd-sriI}
\phantomsection\label{st:c3x-snd-sriE}%
\isastmt{c3x-snd-sriE}
\phantomsection\label{st:c3x-incl}%
\isastmt{c3x-incl}
\phantomsection\label{st:c3x-NA-spT}%
\isastmt{c3x-NA-spT}
\phantomsection\label{st:c3x-riCO-split}%
\isastmt{c3x-riCO-split}
\phantomsection\label{st:cvg-riCOsp-spT}%
\isastmt{cvg-riCOsp-spT}
\phantomsection\label{st:c3x-tr-ind}%
\isastmt{c3x-tr-ind}

\paragraph{Appendix~\ref{app:lvl-top}: facts cited in the proofs on the level table and its lane.}\leavevmode\par
\phantomsection\label{st:lvp-lvl}%
\isastmt{lvp-lvl}
\phantomsection\label{st:lvn-incl-tab}%
\isastmt{lvn-incl-tab}
\phantomsection\label{st:lvn-genuine}%
\isastmt{lvn-genuine}
\phantomsection\label{st:lvn-IN}%
\isastmt{lvn-IN}
\phantomsection\label{st:lvp-CO}%
\isastmt{lvp-CO}
\phantomsection\label{st:lvn-step-cond}%
\isastmt{lvn-step-cond}
\phantomsection\label{st:lvn-step-condCO}%
\isastmt{lvn-step-condCO}
\phantomsection\label{st:lvw-skel}%
\isastmt{lvw-skel}
\phantomsection\label{st:lvw-S-of-skel}%
\isastmt{lvw-S-of-skel}
\phantomsection\label{st:lvw-S-of-skel0}%
\isastmt{lvw-S-of-skel0}
\phantomsection\label{st:lvw-Step}%
\isastmt{lvw-Step}
\phantomsection\label{st:lvw-TIN}%
\isastmt{lvw-TIN}
\phantomsection\label{st:lvw-TOUT}%
\isastmt{lvw-TOUT}
\phantomsection\label{st:lvw-TIN-lv}%
\isastmt{lvw-TIN-lv}
\phantomsection\label{st:lvw-TOUT-lv}%
\isastmt{lvw-TOUT-lv}
\phantomsection\label{st:lvnOK-le}%
\isastmt{lvnOK-le}
\phantomsection\label{st:lvn-closed}%
\isastmt{lvn-closed}
\phantomsection\label{st:lvn-hostv}%
\isastmt{lvn-hostv}
\phantomsection\label{st:lvn-TO-num}%
\isastmt{lvn-TO-num}
\phantomsection\label{st:lvbd-SinB-0}%
\isastmt{lvbd-SinB-0}
\phantomsection\label{st:lvbd-SoutB-0}%
\isastmt{lvbd-SoutB-0}
\phantomsection\label{st:lvn-hostLGB-fires-iff}%
\isastmt{lvn-hostLGB-fires-iff}
\phantomsection\label{st:lvn-goedel2-hostB}%
\isastmt{lvn-goedel2-hostB}
\phantomsection\label{st:c3x-hostLG-iff-bnd}%
\isastmt{c3x-hostLG-iff-bnd}
\phantomsection\label{st:c3x-hostLx-fires-iff}%
\isastmt{c3x-hostLx-fires-iff}
\phantomsection\label{st:c3x-entB-bnd-mono}%
\isastmt{c3x-entB-bnd-mono}
\phantomsection\label{st:sri-derivesB-sub}%
\isastmt{sri-derivesB-sub}
\phantomsection\label{st:chkSriIB-correct}%
\isastmt{chkSriIB-correct}
\phantomsection\label{st:c3x-faithfulD}%
\isastmt{c3x-faithfulD}
\phantomsection\label{st:sc-acc-num}%
\isastmt{sc-acc-num}

\paragraph{Appendix~\ref{app:ct-top}: facts cited in the proofs on the consolidated table.}\leavevmode\par
\phantomsection\label{st:sri-gt-inst}%
\isastmt{sri-gt-inst}
\phantomsection\label{st:sri-ext-entails}%
\isastmt{sri-ext-entails}
\phantomsection\label{st:sri-ext-mor}%
\isastmt{sri-ext-mor}
\phantomsection\label{st:sc-ante-closed}%
\isastmt{sc-ante-closed}
\phantomsection\label{st:sc-u-mor}%
\isastmt{sc-u-mor}
\phantomsection\label{st:sc-contains-univ-wft}%
\isastmt{sc-contains-univ-wft}
\phantomsection\label{st:sc-assign-ext-wft}%
\isastmt{sc-assign-ext-wft}
\phantomsection\label{st:sc-assign-id}%
\isastmt{sc-assign-id}
\phantomsection\label{st:sc-mention-lt}%
\isastmt{sc-mention-lt}
\phantomsection\label{st:scl-WF-omega-tab}%
\isastmt{scl-WF-omega-tab}
\phantomsection\label{st:scq-WF-omega}%
\isastmt{scq-WF-omega}
\phantomsection\label{st:sgu-WF-bh}%
\isastmt{sgu-WF-bh}
\phantomsection\label{st:sc-good-iff}%
\isastmt{sc-good-iff}
\phantomsection\label{st:sri-mor-entails}%
\isastmt{sri-mor-entails}
\phantomsection\label{st:sgq-acc-all-lk}%
\isastmt{sgq-acc-all-lk}
\phantomsection\label{st:scl-ex-sgl-ex}%
\isastmt{scl-ex-sgl-ex}
\phantomsection\label{st:scl-fin-sgl-fin}%
\isastmt{scl-fin-sgl-fin}

\paragraph{Appendix~\ref{app:four-top}: facts cited in the proofs on the four further notation orders.}\leavevmode\par
\phantomsection\label{st:acc-stage-ge-gen}%
\isastmt{acc-stage-ge-gen}
\phantomsection\label{st:sgs-rel-bOpC}%
\isastmt{sgs-rel-bOpC}
\phantomsection\label{st:sgs-rel-oOpC}%
\isastmt{sgs-rel-oOpC}
\phantomsection\label{st:sgs-rel-oOpCK}%
\isastmt{sgs-rel-oOpCK}
\phantomsection\label{st:sgsq-accRelN-pk}%
\isastmt{sgsq-accRelN-pk}
\phantomsection\label{st:sgq-k-inst}%
\isastmt{sgq-k-inst}
\phantomsection\label{st:sgq-tab}%
\isastmt{sgq-tab}
\phantomsection\label{st:sgs-emb}%
\isastmt{sgs-emb}
\phantomsection\label{st:sgb-m-all}%
\isastmt{sgb-m-all}
\phantomsection\label{st:sgb-TI}%
\isastmt{sgb-TI}
\phantomsection\label{st:sgb-IH}%
\isastmt{sgb-IH}
\phantomsection\label{st:sgo-cTI}%
\isastmt{sgo-cTI}
\phantomsection\label{st:sgo-cIH}%
\isastmt{sgo-cIH}
\phantomsection\label{st:sgl-WTI}%
\isastmt{sgl-WTI}
\phantomsection\label{st:sgl-WIH}%
\isastmt{sgl-WIH}
\phantomsection\label{st:sgcw-WF-T}%
\isastmt{sgcw-WF-T}

\paragraph{Appendix~\ref{app:cmp-top}: facts cited in the proofs on the mechanized facts of the comparison section.}\leavevmode\par
\phantomsection\label{st:sgc-via}%
\isastmt{sgc-via}
\phantomsection\label{st:sgc-GTI-of-WF-R}%
\isastmt{sgc-GTI-of-WF-R}
\phantomsection\label{st:sgc-B87-lit-T}%
\isastmt{sgc-B87-lit-T}
\phantomsection\label{st:sgc-B87-uni-T}%
\isastmt{sgc-B87-uni-T}
\phantomsection\label{st:gz-prog-stepR}%
\isastmt{gz-prog-stepR}
\phantomsection\label{st:gzA-con-of-GTI-hyp}%
\isastmt{gzA-con-of-GTI-hyp}
\phantomsection\label{st:sgc-lit-of-T}%
\isastmt{sgc-lit-of-T}
\phantomsection\label{st:sgv-omv-trmWF-natD-wf}%
\isastmt{sgv-omv-trmWF-natD-wf}
\phantomsection\label{st:oOp-bh-bridge}%
\isastmt{oOp-bh-bridge}
\phantomsection\label{st:accRelO-bOpC}%
\isastmt{accRelO-bOpC}
\phantomsection\label{st:accRelO-oOp}%
\isastmt{accRelO-oOp}
\phantomsection\label{st:accRelN-oOp-eq}%
\isastmt{accRelN-oOp-eq}
\phantomsection\label{st:sgq-wf-of-acc-all}%
\isastmt{sgq-wf-of-acc-all}
\phantomsection\label{st:sri-base-omega-true}%
\isastmt{sri-base-omega-true}

\paragraph{The interpretation of the accessibility calculus (\S\ref{sec:interp}).}\leavevmode\par
\phantomsection\label{st:sit-interp}%
\isastmt{sit-interp}
\phantomsection\label{st:sit-interp-dar}%
\isastmt{sit-interp-dar}
\phantomsection\label{st:sit-consistent}%
\isastmt{sit-consistent}
\phantomsection\label{st:cv5-specp-ok}%
\isastmt{cv5-specp-ok}
\phantomsection\label{st:cv5p-W1}%
\isastmt{cv5p-W1}
\phantomsection\label{st:cv5p-W2-x}%
\isastmt{cv5p-W2-x}
\phantomsection\label{st:cv5p-W-inv}%
\isastmt{cv5p-W-inv}
\phantomsection\label{st:cv5-interp-AE}%
\isastmt{cv5-interp-AE}
\phantomsection\label{st:cv5-interp-dar}%
\isastmt{cv5-interp-dar}
\phantomsection\label{st:cv5-consistent}%
\isastmt{cv5-consistent}
\phantomsection\label{st:cv5-Sd-read}%
\isastmt{cv5-Sd-read}
\phantomsection\label{st:cv5-Kd-read}%
\isastmt{cv5-Kd-read}
\phantomsection\label{st:cv5-Ld-read}%
\isastmt{cv5-Ld-read}
\phantomsection\label{st:sit-ind-ax}%
\isastmt{sit-ind-ax}
\phantomsection\label{st:sit-rgd-iff}%
\isastmt{sit-rgd-iff}
\phantomsection\label{st:sit-derives-sub}%
\isastmt{sit-derives-sub}
\phantomsection\label{st:sit-ind-axiom}%
\isastmt{sit-ind-axiom}
\phantomsection\label{st:sit-fp-inv}%
\isastmt{sit-fp-inv}
\phantomsection\label{st:sit-prS-all}%
\isastmt{sit-prS-all}
\phantomsection\label{st:sit-prS-host}%
\isastmt{sit-prS-host}
\phantomsection\label{st:sit-S2-ok}%
\isastmt{sit-S2-ok}
\phantomsection\label{st:sit-S2-ind-host}%
\isastmt{sit-S2-ind-host}
\phantomsection\label{st:sit-S2-clo-host}%
\isastmt{sit-S2-clo-host}
\phantomsection\label{st:sit-S2-inv-host}%
\isastmt{sit-S2-inv-host}
\phantomsection\label{st:sgu-consistent}%
\isastmt{sgu-consistent}

\paragraph{Further facts of the interpretation (\S\ref{app:cmp-interp}).}\leavevmode\par
\phantomsection\label{st:sit-weakG}%
\isastmt{sit-weakG}
\phantomsection\label{st:sit-weakD}%
\isastmt{sit-weakD}
\phantomsection\label{st:sit-rename}%
\isastmt{sit-rename}
\phantomsection\label{st:sit-subst1}%
\isastmt{sit-subst1}
\phantomsection\label{st:sit-cut}%
\isastmt{sit-cut}
\phantomsection\label{st:sit-eq-sym}%
\isastmt{sit-eq-sym}
\phantomsection\label{st:sit-eq-trans}%
\isastmt{sit-eq-trans}
\phantomsection\label{st:sit-eq-congS}%
\isastmt{sit-eq-congS}
\phantomsection\label{st:sit-eq-congC}%
\isastmt{sit-eq-congC}
\phantomsection\label{st:sit-eq-cong-tm}%
\isastmt{sit-eq-cong-tm}
\phantomsection\label{st:sit-eq-replB}%
\isastmt{sit-eq-replB}
\phantomsection\label{st:sit-derives-ok}%
\isastmt{sit-derives-ok}
\phantomsection\label{st:sit-W-eq}%
\isastmt{sit-W-eq}
\phantomsection\label{st:sit-W-ok}%
\isastmt{sit-W-ok}
\phantomsection\label{st:sit-Phi-pos}%
\isastmt{sit-Phi-pos}
\phantomsection\label{st:sit-unfold}%
\isastmt{sit-unfold}
\phantomsection\label{st:sit-body-id}%
\isastmt{sit-body-id}
\phantomsection\label{st:sit-tr-subst}%
\isastmt{sit-tr-subst}
\phantomsection\label{st:sit-tr-s0}%
\isastmt{sit-tr-s0}
\phantomsection\label{st:sit-tr-sg}%
\isastmt{sit-tr-sg}
\phantomsection\label{st:sit-clo-ax}%
\isastmt{sit-clo-ax}
\phantomsection\label{st:sit-clo-rule}%
\isastmt{sit-clo-rule}
\phantomsection\label{st:sit-ind-rule}%
\isastmt{sit-ind-rule}
\phantomsection\label{st:sit-step}%
\isastmt{sit-step}
\phantomsection\label{st:sit-interp-gen}%
\isastmt{sit-interp-gen}
\phantomsection\label{st:sit-tr-impI}%
\isastmt{sit-tr-impI}
\phantomsection\label{st:sit-tr-impE}%
\isastmt{sit-tr-impE}
\phantomsection\label{st:sit-ax-eqs}%
\isastmt{sit-ax-eqs}
\phantomsection\label{st:sit-ax-suc}%
\isastmt{sit-ax-suc}
\phantomsection\label{st:sit-rgd-B}%
\isastmt{sit-rgd-B}
\phantomsection\label{st:sit-dar-rgd}%
\isastmt{sit-dar-rgd}
\phantomsection\label{st:sit-interp-ar}%
\isastmt{sit-interp-ar}
\phantomsection\label{st:sit-zero-or-suc}%
\isastmt{sit-zero-or-suc}
\phantomsection\label{st:sit-ZS-host}%
\isastmt{sit-ZS-host}

\paragraph{The termination sentences: the bound theorems and the derivability predicates at the finite levels, their union, at $\omega$ and at level~1 (\S\ref{sec:cmp-term}).}\leavevmode\par
\phantomsection\label{st:b87c-matrix}%
\isastmt{b87c-matrix}
\phantomsection\label{st:b87c-bound}%
\isastmt{b87c-bound}
\phantomsection\label{st:b87c-not-thm40}%
\isastmt{b87c-not-thm40}
\phantomsection\label{st:b87cw-matrix}%
\isastmt{b87cw-matrix}
\phantomsection\label{st:b87c-boundW}%
\isastmt{b87c-boundW}
\phantomsection\label{st:b87c-not-thm40W}%
\isastmt{b87c-not-thm40W}
\phantomsection\label{st:b87c-bound-uni}%
\isastmt{b87c-bound-uni}
\phantomsection\label{st:b87c-not-thm40-uni}%
\isastmt{b87c-not-thm40-uni}
\phantomsection\label{st:idv-shift}%
\isastmt{idv-shift}
\phantomsection\label{st:idv-prv-mono}%
\isastmt{idv-prv-mono}
\phantomsection\label{st:idv-prv-Tot}%
\isastmt{idv-prv-Tot}
\phantomsection\label{st:idv-thm40}%
\isastmt{idv-thm40}
\phantomsection\label{st:idv-not-B87}%
\isastmt{idv-not-B87}
\phantomsection\label{st:idv-prv-sent-ctrl}%
\isastmt{idv-prv-sent-ctrl}
\phantomsection\label{st:idv-prv-consistent}%
\isastmt{idv-prv-consistent}
\phantomsection\label{st:idv-prv-ctrl}%
\isastmt{idv-prv-ctrl}
\phantomsection\label{st:idv-pl1-sound}%
\isastmt{idv-pl1-sound}
\phantomsection\label{st:idu-not-B87U}%
\isastmt{idu-not-B87U}
\phantomsection\label{st:idv-prv-inst}%
\isastmt{idv-prv-inst}
\phantomsection\label{st:idv-pair}%
\isastmt{idv-pair}
\phantomsection\label{st:idw-ax}%
\isastmt{idw-ax}
\phantomsection\label{st:idw-thm40}%
\isastmt{idw-thm40}
\phantomsection\label{st:idw-shift}%
\isastmt{idw-shift}
\phantomsection\label{st:idw-not-B87W}%
\isastmt{idw-not-B87W}
\phantomsection\label{st:idw-not-B87W-idu}%
\isastmt{idw-not-B87W-idu}
\phantomsection\label{st:idw-prv-of-idu}%
\isastmt{idw-prv-of-idu}
\phantomsection\label{st:idw-prv-sent-ctrl}%
\isastmt{idw-prv-sent-ctrl}
\phantomsection\label{st:idw-prv-consistent}%
\isastmt{idw-prv-consistent}
\phantomsection\label{st:idw-prv-ctrl}%
\isastmt{idw-prv-ctrl}
\phantomsection\label{st:id1-thm40}%
\isastmt{id1-thm40}
\phantomsection\label{st:id1-not-B87}%
\isastmt{id1-not-B87}
\phantomsection\label{st:id1-B87-shift}%
\isastmt{id1-B87-shift}
\phantomsection\label{st:id1-prv-consistent}%
\isastmt{id1-prv-consistent}
\phantomsection\label{st:id1-prv-sent-ctrl}%
\isastmt{id1-prv-sent-ctrl}
\phantomsection\label{st:id1-prv-ctrl}%
\isastmt{id1-prv-ctrl}
\phantomsection\label{st:id1-pl1-sound}%
\isastmt{id1-pl1-sound}

\paragraph{$\WF(\ltbh)$ and $\WF(\ltk k)$: the facts cited and the descent and induction forms through the predicates at the finite levels (\S\ref{sec:cmp-wfk}).}\leavevmode\par
\phantomsection\label{st:pr2fi-sgcLtIdx}%
\isastmt{pr2fi-sgcLtIdx}
\phantomsection\label{st:b87c-nodesc-iff}%
\isastmt{b87c-nodesc-iff}
\phantomsection\label{st:b87c-bound-desc}%
\isastmt{b87c-bound-desc}
\phantomsection\label{st:idv-W}%
\isastmt{idv-W}
\phantomsection\label{st:idv-not-desc}%
\isastmt{idv-not-desc}
\phantomsection\label{st:idv-not-TI-lv}%
\isastmt{idv-not-TI-lv}
\phantomsection\label{st:idv-TI-k-B87}%
\isastmt{idv-TI-k-B87}
\phantomsection\label{st:idv-Lbh-rel}%
\isastmt{idv-Lbh-rel}
\phantomsection\label{st:idv-bh-desc}%
\isastmt{idv-bh-desc}
\phantomsection\label{st:idv-TIbh-B87}%
\isastmt{idv-TIbh-B87}
\phantomsection\label{st:idv-not-TIbh1}%
\isastmt{idv-not-TIbh1}

\paragraph{$\WF(\ltw)$: the facts cited and the descent and induction forms through the predicate of the union (\S\ref{sec:cmp-wfw}).}\leavevmode\par
\phantomsection\label{st:pr2fi-sgcLtUIdx}%
\isastmt{pr2fi-sgcLtUIdx}
\phantomsection\label{st:b87c-nodescU-iff}%
\isastmt{b87c-nodescU-iff}
\phantomsection\label{st:b87c-bound-descU}%
\isastmt{b87c-bound-descU}
\phantomsection\label{st:idu-W}%
\isastmt{idu-W}
\phantomsection\label{st:idu-not-descU}%
\isastmt{idu-not-descU}
\phantomsection\label{st:idu-not-TI-U}%
\isastmt{idu-not-TI-U}

\paragraph{Facts cited for the truth of the termination sentences (\S\ref{sec:cmp-limits}).}\leavevmode\par
\phantomsection\label{st:b87-terminates}%
\isastmt{b87-terminates}
\phantomsection\label{st:b87w-terminates}%
\isastmt{b87w-terminates}
\phantomsection\label{st:sgcw-rd}%
\isastmt{sgcw-rd}

\paragraph{Facts cited for the finite tables for $\ltk k$ (\S\ref{sec:cmp-upper}).}\leavevmode\par
\phantomsection\label{st:sgk-WF-otk}%
\isastmt{sgk-WF-otk}
\phantomsection\label{st:sgk-B87-lit}%
\isastmt{sgk-B87-lit}

\paragraph{The descent and induction forms at $\omega$ and the facts cited for $\WF(\ltq)$, with the embedding of the port at $\omega$ into the own-terms system (\S\ref{sec:cmp-wfq}).}\leavevmode\par
\phantomsection\label{st:idw-Rq-def}%
\isastmt{idw-Rq-def}
\phantomsection\label{st:idw-Rq-sgq}%
\isastmt{idw-Rq-sgq}
\phantomsection\label{st:idw-Sq-def}%
\isastmt{idw-Sq-def}
\phantomsection\label{st:idw-Sq-val}%
\isastmt{idw-Sq-val}
\phantomsection\label{st:sgcw-od-read}%
\isastmt{sgcw-od-read}
\phantomsection\label{st:b87cw-lt-read}%
\isastmt{b87cw-lt-read}
\phantomsection\label{st:b87cw-nodesc-iff}%
\isastmt{b87cw-nodesc-iff}
\phantomsection\label{st:idw-ND-q-iff}%
\isastmt{idw-ND-q-iff}
\phantomsection\label{st:b87cw-bound-desc}%
\isastmt{b87cw-bound-desc}
\phantomsection\label{st:idw-not-descW}%
\isastmt{idw-not-descW}
\phantomsection\label{st:idw-thmW}%
\isastmt{idw-thmW}
\phantomsection\label{st:idw-not-TI-q}%
\isastmt{idw-not-TI-q}
\phantomsection\label{st:idw-not-descW-idu}%
\isastmt{idw-not-descW-idu}
\phantomsection\label{st:idw-not-TI-q-idu}%
\isastmt{idw-not-TI-q-idu}
\phantomsection\label{st:b87w-embw-lt}%
\isastmt{b87w-embw-lt}
\phantomsection\label{st:bwe-emb}%
\isastmt{bwe-emb}
\phantomsection\label{st:bwe-down}%
\isastmt{bwe-down}
\phantomsection\label{st:bwe-top0-seg}%
\isastmt{bwe-top0-seg}
\phantomsection\label{st:bwe-c-def}%
\isastmt{bwe-c-def}
\phantomsection\label{st:bwe-code-emb}%
\isastmt{bwe-code-emb}
\phantomsection\label{st:bwe-fld-rd}%
\isastmt{bwe-fld-rd}
\phantomsection\label{st:bwe-fld-iso}%
\isastmt{bwe-fld-iso}
\phantomsection\label{st:bwe-out}%
\isastmt{bwe-out}
\phantomsection\label{st:bwe-not-below0}%
\isastmt{bwe-not-below0}

\paragraph{Further facts cited with the bound theorems (\S\ref{app:cmp-bound}).}\leavevmode\par
\phantomsection\label{st:b87c-step}%
\isastmt{b87c-step}
\phantomsection\label{st:ot-wf-cnt}%
\isastmt{ot-wf-cnt}
\phantomsection\label{st:b87c-H-unf}%
\isastmt{b87c-H-unf}
\phantomsection\label{st:b87c-H-core}%
\isastmt{b87c-H-core}
\phantomsection\label{st:b87c-lem36a}%
\isastmt{b87c-lem36a}
\phantomsection\label{st:b87cw-lem36a}%
\isastmt{b87cw-lem36a}
\phantomsection\label{st:b87c-H-num}%
\isastmt{b87c-H-num}
\phantomsection\label{st:b87c-test-D01}%
\isastmt{b87c-test-D01}
\phantomsection\label{st:b87c-c-cnk}%
\isastmt{b87c-c-cnk}
\phantomsection\label{st:b87cw-c-seq}%
\isastmt{b87cw-c-seq}
\phantomsection\label{st:pr2fi-oSeq}%
\isastmt{pr2fi-oSeq}
\phantomsection\label{st:sgcw-reading}%
\isastmt{sgcw-reading}
\phantomsection\label{st:pr2fi-oSeqU-eq}%
\isastmt{pr2fi-oSeqU-eq}
\phantomsection\label{st:b87c-no-witness}%
\isastmt{b87c-no-witness}
\phantomsection\label{st:b87c-lt-read}%
\isastmt{b87c-lt-read}
\phantomsection\label{st:b87-two}%
\isastmt{b87-two}
\phantomsection\label{st:b87c-nodesc-iff-rel}%
\isastmt{b87c-nodesc-iff-rel}
\phantomsection\label{st:b87c-emb-fs}%
\isastmt{b87c-emb-fs}
\phantomsection\label{st:b87c-emb-H}%
\isastmt{b87c-emb-H}
\phantomsection\label{st:b87w-embq-rho}%
\isastmt{b87w-embq-rho}
\phantomsection\label{st:pr2fi-oEmbQ-code}%
\isastmt{pr2fi-oEmbQ-code}
\phantomsection\label{st:sgcw-od-pjp}%
\isastmt{sgcw-od-pjp}
\phantomsection\label{st:b87w-seq-valid}%
\isastmt{b87w-seq-valid}
\phantomsection\label{st:b87cw-bound-desc-tight}%
\isastmt{b87cw-bound-desc-tight}
\phantomsection\label{st:b87cw-desc-live}%
\isastmt{b87cw-desc-live}

\paragraph{Section~4 of Buchholz 1987 at every finite level (\S\ref{app:cmp-idv}).}\leavevmode\par
\phantomsection\label{st:idv-remark}%
\isastmt{idv-remark}
\phantomsection\label{st:idv-D-unf}%
\isastmt{idv-D-unf}
\phantomsection\label{st:idv-cstage}%
\isastmt{idv-cstage}
\phantomsection\label{st:idv-ll-T}%
\isastmt{idv-ll-T}
\phantomsection\label{st:idv-l41a}%
\isastmt{idv-l41a}
\phantomsection\label{st:idv-l41b}%
\isastmt{idv-l41b}
\phantomsection\label{st:idv-l42a}%
\isastmt{idv-l42a}
\phantomsection\label{st:idv-l42b}%
\isastmt{idv-l42b}
\phantomsection\label{st:idv-l42c}%
\isastmt{idv-l42c}
\phantomsection\label{st:idv-inv}%
\isastmt{idv-inv}
\phantomsection\label{st:idv-l43-and1}%
\isastmt{idv-l43-and1}
\phantomsection\label{st:idv-l43-and2}%
\isastmt{idv-l43-and2}
\phantomsection\label{st:idv-l43-all}%
\isastmt{idv-l43-all}
\phantomsection\label{st:idv-l43-Pl}%
\isastmt{idv-l43-Pl}
\phantomsection\label{st:idv-l43-NPl}%
\isastmt{idv-l43-NPl}
\phantomsection\label{st:idv-inv-or}%
\isastmt{idv-inv-or}
\phantomsection\label{st:idv-l44}%
\isastmt{idv-l44}
\phantomsection\label{st:idv-l45}%
\isastmt{idv-l45}
\phantomsection\label{st:idv-l45-it}%
\isastmt{idv-l45-it}
\phantomsection\label{st:idv-l46}%
\isastmt{idv-l46}
\phantomsection\label{st:idv-prl-step}%
\isastmt{idv-prl-step}
\phantomsection\label{st:idv-l46-ctrl}%
\isastmt{idv-l46-ctrl}
\phantomsection\label{st:idv-l47}%
\isastmt{idv-l47}
\phantomsection\label{st:idv-l48}%
\isastmt{idv-l48}
\phantomsection\label{st:idv-l47-gen}%
\isastmt{idv-l47-gen}
\phantomsection\label{st:idv-l49a}%
\isastmt{idv-l49a}
\phantomsection\label{st:idv-l49b}%
\isastmt{idv-l49b}
\phantomsection\label{st:idv-l410}%
\isastmt{idv-l410}
\phantomsection\label{st:idv-l411}%
\isastmt{idv-l411}
\phantomsection\label{st:idv-l410-Pl}%
\isastmt{idv-l410-Pl}
\phantomsection\label{st:idv-l412}%
\isastmt{idv-l412}
\phantomsection\label{st:idv-l412-prop}%
\isastmt{idv-l412-prop}
\phantomsection\label{st:idv-l412-gen}%
\isastmt{idv-l412-gen}
\phantomsection\label{st:idv-G-inst}%
\isastmt{idv-G-inst}
\phantomsection\label{st:idv-kG-star}%
\isastmt{idv-kG-star}
\phantomsection\label{st:idv-l413}%
\isastmt{idv-l413}
\phantomsection\label{st:idv-l413-ctrl}%
\isastmt{idv-l413-ctrl}
\phantomsection\label{st:idv-ax-sent}%
\isastmt{idv-ax-sent}
\phantomsection\label{st:idv-ax-LID}%
\isastmt{idv-ax-LID}
\phantomsection\label{st:idv-prv-ax}%
\isastmt{idv-prv-ax}
\phantomsection\label{st:idv-prv-cuts}%
\isastmt{idv-prv-cuts}
\phantomsection\label{st:idv-prv-mp}%
\isastmt{idv-prv-mp}
\phantomsection\label{st:idv-prop2}%
\isastmt{idv-prop2}
\phantomsection\label{st:idv-prop2-sent}%
\isastmt{idv-prop2-sent}
\phantomsection\label{st:idv-rm0}%
\isastmt{idv-rm0}
\phantomsection\label{st:idv-prop1}%
\isastmt{idv-prop1}
\phantomsection\label{st:idv-allc-kb}%
\isastmt{idv-allc-kb}
\phantomsection\label{st:idv-ax-qfR}%
\isastmt{idv-ax-qfR}
\phantomsection\label{st:idv-ax-ind}%
\isastmt{idv-ax-ind}
\phantomsection\label{st:idv-ax-p1}%
\isastmt{idv-ax-p1}
\phantomsection\label{st:idv-ax-p2}%
\isastmt{idv-ax-p2}
\phantomsection\label{st:idv-pl-inst}%
\isastmt{idv-pl-inst}
\phantomsection\label{st:idv-eq-kb}%
\isastmt{idv-eq-kb}
\phantomsection\label{st:idv-l414}%
\isastmt{idv-l414}
\phantomsection\label{st:idv-l414-1}%
\isastmt{idv-l414-1}
\phantomsection\label{st:idv-cuts}%
\isastmt{idv-cuts}
\phantomsection\label{st:idv-ax-pair-Q}%
\isastmt{idv-ax-pair-Q}
\phantomsection\label{st:idv-prv-Tot-wit}%
\isastmt{idv-prv-Tot-wit}
\phantomsection\label{st:idv-prv-Tot-sub}%
\isastmt{idv-prv-Tot-sub}
\phantomsection\label{st:idv-prv-Tot-rec}%
\isastmt{idv-prv-Tot-rec}
\phantomsection\label{st:idv-W-pl1}%
\isastmt{idv-W-pl1}
\phantomsection\label{st:idv-AE-mono}%
\isastmt{idv-AE-mono}
\phantomsection\label{st:idu-TI-B87}%
\isastmt{idu-TI-B87}
\phantomsection\label{st:idv-thm40-ctrl}%
\isastmt{idv-thm40-ctrl}

\paragraph{Section~4 of Buchholz 1987 at level~$\omega$ (\S\ref{app:cmp-idw}).}\leavevmode\par
\phantomsection\label{st:idw-prv-of-ax}%
\isastmt{idw-prv-of-ax}
\phantomsection\label{st:idw-prv-of-idv}%
\isastmt{idw-prv-of-idv}
\phantomsection\label{st:idw-ax-new-ctrl}%
\isastmt{idw-ax-new-ctrl}
\phantomsection\label{st:idw-cstage}%
\isastmt{idw-cstage}
\phantomsection\label{st:idw-l45}%
\isastmt{idw-l45}
\phantomsection\label{st:idw-l46}%
\isastmt{idw-l46}
\phantomsection\label{st:idw-l47}%
\isastmt{idw-l47}
\phantomsection\label{st:idw-l48-omega}%
\isastmt{idw-l48-omega}
\phantomsection\label{st:idw-prop1w}%
\isastmt{idw-prop1w}
\phantomsection\label{st:idw-inst-P2T}%
\isastmt{idw-inst-P2T}
\phantomsection\label{st:idw-l414}%
\isastmt{idw-l414}
\phantomsection\label{st:idw-H-dom}%
\isastmt{idw-H-dom}
\phantomsection\label{st:idw-F4-bound}%
\isastmt{idw-F4-bound}
\phantomsection\label{st:idw-DescW-def}%
\isastmt{idw-DescW-def}
\phantomsection\label{st:idw-Tsh-bound}%
\isastmt{idw-Tsh-bound}
\phantomsection\label{st:idw-ax-Q}%
\isastmt{idw-ax-Q}
\phantomsection\label{st:idw-TI-q-sent}%
\isastmt{idw-TI-q-sent}
\phantomsection\label{st:idw-TI-false}%
\isastmt{idw-TI-false}
\phantomsection\label{st:idw-TI-ctrl}%
\isastmt{idw-TI-ctrl}
\phantomsection\label{st:idw-NDS-ctrl}%
\isastmt{idw-NDS-ctrl}

\paragraph{Section~4 of Buchholz 1987 at level~1, with the facts of its section~3 and of the syntax that it uses (\S\ref{app:cmp-id1}).}\leavevmode\par
\phantomsection\label{st:id1s-l31a}%
\isastmt{id1s-l31a}
\phantomsection\label{st:id1s-l38b}%
\isastmt{id1s-l38b}
\phantomsection\label{st:id1i-cstage}%
\isastmt{id1i-cstage}
\phantomsection\label{st:id1i-l41a}%
\isastmt{id1i-l41a}
\phantomsection\label{st:id1i-l41b}%
\isastmt{id1i-l41b}
\phantomsection\label{st:id1i-l42a}%
\isastmt{id1i-l42a}
\phantomsection\label{st:id1i-l42b}%
\isastmt{id1i-l42b}
\phantomsection\label{st:id1i-l42c}%
\isastmt{id1i-l42c}
\phantomsection\label{st:id1i-inv}%
\isastmt{id1i-inv}
\phantomsection\label{st:id1i-l43-and1}%
\isastmt{id1i-l43-and1}
\phantomsection\label{st:id1i-l43-and2}%
\isastmt{id1i-l43-and2}
\phantomsection\label{st:id1i-l43-all}%
\isastmt{id1i-l43-all}
\phantomsection\label{st:id1i-l44}%
\isastmt{id1i-l44}
\phantomsection\label{st:id1i-l45}%
\isastmt{id1i-l45}
\phantomsection\label{st:id1i-l45-it}%
\isastmt{id1i-l45-it}
\phantomsection\label{st:id1i-l46}%
\isastmt{id1i-l46}
\phantomsection\label{st:id1i-l47}%
\isastmt{id1i-l47}
\phantomsection\label{st:id1i-l47-gen}%
\isastmt{id1i-l47-gen}
\phantomsection\label{st:id1i-l48}%
\isastmt{id1i-l48}
\phantomsection\label{st:id1i-l49a}%
\isastmt{id1i-l49a}
\phantomsection\label{st:id1i-l49b}%
\isastmt{id1i-l49b}
\phantomsection\label{st:id1i-l410}%
\isastmt{id1i-l410}
\phantomsection\label{st:id1i-l411}%
\isastmt{id1i-l411}
\phantomsection\label{st:id1i-l411-1}%
\isastmt{id1i-l411-1}
\phantomsection\label{st:id1i-l412}%
\isastmt{id1i-l412}
\phantomsection\label{st:id1i-l412-gen}%
\isastmt{id1i-l412-gen}
\phantomsection\label{st:id1i-l413}%
\isastmt{id1i-l413}
\phantomsection\label{st:id1i-Om-dom}%
\isastmt{id1i-Om-dom}
\phantomsection\label{st:id1i-Om-fs}%
\isastmt{id1i-Om-fs}
\phantomsection\label{st:id1i-prop1}%
\isastmt{id1i-prop1}
\phantomsection\label{st:id1i-ax-qfR}%
\isastmt{id1i-ax-qfR}
\phantomsection\label{st:id1i-ax-ind}%
\isastmt{id1i-ax-ind}
\phantomsection\label{st:id1i-ax-p1}%
\isastmt{id1i-ax-p1}
\phantomsection\label{st:id1i-ax-p2}%
\isastmt{id1i-ax-p2}
\phantomsection\label{st:id1i-ax-leib}%
\isastmt{id1i-ax-leib}
\phantomsection\label{st:id1i-prop2}%
\isastmt{id1i-prop2}
\phantomsection\label{st:id1i-prop2-0}%
\isastmt{id1i-prop2-0}
\phantomsection\label{st:id1i-l414}%
\isastmt{id1i-l414}
\phantomsection\label{st:id1i-l414-1}%
\isastmt{id1i-l414-1}
\phantomsection\label{st:id1i-cuts}%
\isastmt{id1i-cuts}
\phantomsection\label{st:id1-B87-shift-pl1}%
\isastmt{id1-B87-shift-pl1}
\phantomsection\label{st:id1-ax-Refl}%
\isastmt{id1-ax-Refl}
\phantomsection\label{st:id1-prv-mp}%
\isastmt{id1-prv-mp}
\phantomsection\label{st:id1i-arr9}%
\isastmt{id1i-arr9}
\phantomsection\label{st:id1-star-N}%
\isastmt{id1-star-N}
\phantomsection\label{st:id1-star-N-cex}%
\isastmt{id1-star-N-cex}
\phantomsection\label{st:id1-rN-star}%
\isastmt{id1-rN-star}
\phantomsection\label{st:id1i-numN-kb}%
\isastmt{id1i-numN-kb}
\phantomsection\label{st:id1i-numN-v}%
\isastmt{id1i-numN-v}

\paragraph{Further facts cited in the proofs at the notation order (\S\ref{app:lvl-cnf}).}\leavevmode\par
\phantomsection\label{st:lvg-step-cond}%
\isastmt{lvg-step-cond}
\phantomsection\label{st:lcx-IN}%
\isastmt{lcx-IN}
\phantomsection\label{st:lcx-CO}%
\isastmt{lcx-CO}
\phantomsection\label{st:lcx-X}%
\isastmt{lcx-X}
\phantomsection\label{st:lcx-conj-in}%
\isastmt{lcx-conj-in}
\phantomsection\label{st:lvgOK-B}%
\isastmt{lvgOK-B}
\phantomsection\label{st:lvg-OK-kit}%
\isastmt{lvg-OK-kit}
\phantomsection\label{st:lcl-Con0g}%
\isastmt{lcl-Con0g}
\phantomsection\label{st:lcl-COg}%
\isastmt{lcl-COg}
\phantomsection\label{st:lvg-goedel2}%
\isastmt{lvg-goedel2}
\phantomsection\label{st:lnp-cnf-dn}%
\isastmt{lnp-cnf-dn}
\phantomsection\label{st:c3-antisym}%
\isastmt{c3-antisym}
\phantomsection\label{st:lvp-RIiOg}%
\isastmt{lvp-RIiOg}
\phantomsection\label{st:tcm-lvwMg}%
\isastmt{tcm-lvwMg}
\phantomsection\label{st:lvw-Sing}%
\isastmt{lvw-Sing}
\phantomsection\label{st:lvw-Soutg}%
\isastmt{lvw-Soutg}
\phantomsection\label{st:tc0-cS-pt}%
\isastmt{tc0-cS-pt}
\phantomsection\label{st:lcd-fin-lt-omR}%
\isastmt{lcd-fin-lt-omR}
\phantomsection\label{st:lcd-om-lt-om1R}%
\isastmt{lcd-om-lt-om1R}
\phantomsection\label{st:sgv-wpI-allW}%
\isastmt{sgv-wpI-allW}
\phantomsection\label{st:lg-B-num}%
\isastmt{lg-B-num}
\phantomsection\label{st:ir-impI-bool}%
\isastmt{ir-impI-bool}
\phantomsection\label{st:tc0-V-mem-setg}%
\isastmt{tc0-V-mem-setg}
\phantomsection\label{st:tc0-tout-set}%
\isastmt{tc0-tout-set}
\phantomsection\label{st:tc0-V-mem-set}%
\isastmt{tc0-V-mem-set}
\phantomsection\label{st:lvg-hostK}%
\isastmt{lvg-hostK}
\phantomsection\label{st:lvo-trcG0g}%
\isastmt{lvo-trcG0g}
\phantomsection\label{st:lvo-trc0g}%
\isastmt{lvo-trc0g}
\phantomsection\label{st:lvo-Ttg}%
\isastmt{lvo-Ttg}
\phantomsection\label{st:lvp-RIoAg}%
\isastmt{lvp-RIoAg}
\phantomsection\label{st:tcs-synR}%
\isastmt{tcs-synR}
\phantomsection\label{st:tcs-cS-eq}%
\isastmt{tcs-cS-eq}
\phantomsection\label{st:tcs-cS-pt}%
\isastmt{tcs-cS-pt}
\phantomsection\label{st:c3x-DI}%
\isastmt{c3x-DI}
\phantomsection\label{st:tc0-walk-out}%
\isastmt{tc0-walk-out}
\phantomsection\label{st:tc0-Set-intro}%
\isastmt{tc0-Set-intro}
\phantomsection\label{st:tc0-Set-tag}%
\isastmt{tc0-Set-tag}

\paragraph{The fact on \iga with bivalence of the truth atom (\S\ref{sec:intro}).}\leavevmode\par
\phantomsection\label{st:itb-not-proof-grounded}%
\isastmt{itb-not-proof-grounded}

\paragraph{The negation of a rule-implication (\S\ref{sec:offers}).}\leavevmode\par
\phantomsection\label{st:sri-ri-not-refuted}%
\isastmt{sri-ri-not-refuted}

\paragraph{Second incompleteness at tables with primitive recursive coders, at indices with the interface (\cref{thm:g2}).}\leavevmode\par
\phantomsection\label{st:hgt-goedel2-ix}%
\isastmt{hgt-goedel2-ix}
\phantomsection\label{st:hgt-ix-ex}%
\isastmt{hgt-ix-ex}
\phantomsection\label{st:hgt-goedel2-tab}%
\isastmt{hgt-goedel2-tab}

\paragraph{Further sentences and second incompleteness at the universal and the consolidated tables (\cref{thm:cderive}).}\leavevmode\par
\phantomsection\label{st:sgsc-WF}%
\isastmt{sgsc-WF}
\phantomsection\label{st:sgsc-separation}%
\isastmt{sgsc-separation}
\phantomsection\label{st:sgcw-B87W-sc}%
\isastmt{sgcw-B87W-sc}
\phantomsection\label{st:hgt-rku-goedel2}%
\isastmt{hgt-rku-goedel2}
\phantomsection\label{st:hgt-P0-goedel2}%
\isastmt{hgt-P0-goedel2}
\phantomsection\label{st:hgt-Q-goedel2}%
\isastmt{hgt-Q-goedel2}

\paragraph{The proper inclusion at $\omega$, $\omega+1$ and induction along the notation order (\S\ref{sec:lanecnf}).}\leavevmode\par
\phantomsection\label{st:lcd-proper-om-om1}%
\isastmt{lcd-proper-om-om1}
\phantomsection\label{st:lcd-proper-om-om1-set}%
\isastmt{lcd-proper-om-om1-set}
\phantomsection\label{st:lcd-ind}%
\isastmt{lcd-ind}
\phantomsection\label{st:lcz-indg}%
\isastmt{lcz-indg}

\paragraph{Truth-in and truth-out at the notation order (\cref{thm:open}).}\leavevmode\par
\phantomsection\label{st:lcd-Sin}%
\isastmt{lcd-Sin}
\phantomsection\label{st:lcd-Sout}%
\isastmt{lcd-Sout}

\paragraph{The control for the slot restriction of the fixed-point grammar (\cref{prop:slotgram}).}\leavevmode\par
\phantomsection\label{st:sgfr-contra}%
\isastmt{sgfr-contra}
\phantomsection\label{st:sgfr-landed-consistent}%
\isastmt{sgfr-landed-consistent}
\phantomsection\label{st:sgfR-pos-ri}%
\isastmt{sgfR-pos-ri}
\phantomsection\label{st:sgfr-Phi-def}%
\isastmt{sgfr-Phi-def}
\phantomsection\label{st:sgfr-c-def}%
\isastmt{sgfr-c-def}
\phantomsection\label{st:sgfr-pos-relaxed}%
\isastmt{sgfr-pos-relaxed}
\phantomsection\label{st:sgfr-not-pos-landed}%
\isastmt{sgfr-not-pos-landed}
\phantomsection\label{st:sgfr-contra-both}%
\isastmt{sgfr-contra-both}
\phantomsection\label{st:sgfr-contra-gen}%
\isastmt{sgfr-contra-gen}
\phantomsection\label{st:sgfR-of-sgf}%
\isastmt{sgfR-of-sgf}
\phantomsection\label{st:sgfR-of-gfix}%
\isastmt{sgfR-of-gfix}
\phantomsection\label{st:sgfr-host}%
\isastmt{sgfr-host}
\phantomsection\label{st:sgfr-host-both}%
\isastmt{sgfr-host-both}
\phantomsection\label{st:sgfr-landed-sound}%
\isastmt{sgfr-landed-sound}
\phantomsection\label{st:sgfr-N-of-neg}%
\isastmt{sgfr-N-of-neg}

\paragraph{The reflection sentence for \iga at the truth-constant table (\cref{prop:rfn}).}\leavevmode\par
\phantomsection\label{st:c3-T-Rfn}%
\isastmt{c3-T-Rfn}
\phantomsection\label{st:c3-Rfn-sep}%
\isastmt{c3-Rfn-sep}
\phantomsection\label{st:c3-Rfn}%
\isastmt{c3-Rfn}
\phantomsection\label{st:c3-ConIGA-of-Rfn}%
\isastmt{c3-ConIGA-of-Rfn}
\phantomsection\label{st:c3-Rfn-not-iga}%
\isastmt{c3-Rfn-not-iga}
\phantomsection\label{st:c3Rfn-def}%
\isastmt{c3Rfn-def}
\phantomsection\label{st:c3RfnI-def}%
\isastmt{c3RfnI-def}
\phantomsection\label{st:iChkD-def}%
\isastmt{iChkD-def}
\phantomsection\label{st:c3-root-preG}%
\isastmt{c3-root-preG}

\paragraph{The level-$1$ sentences at $\Tbh$ (\cref{prop:bh1}).}\leavevmode\par
\phantomsection\label{st:sgb-T-WF-ot1}%
\isastmt{sgb-T-WF-ot1}
\phantomsection\label{st:sgb-T-B87-lit1}%
\isastmt{sgb-T-B87-lit1}
\phantomsection\label{st:sgbb-WF-ot1}%
\isastmt{sgbb-WF-ot1}
\phantomsection\label{st:sgb-B87-lit1}%
\isastmt{sgb-B87-lit1}
\phantomsection\label{st:sgbb-transport}%
\isastmt{sgbb-transport}
\phantomsection\label{st:sgbb-lt}%
\isastmt{sgbb-lt}
\phantomsection\label{st:sgbb-cnt}%
\isastmt{sgbb-cnt}
\phantomsection\label{st:sgbb-val}%
\isastmt{sgbb-val}
\phantomsection\label{st:sgbb-gb}%
\isastmt{sgbb-gb}
\phantomsection\label{st:sgbb-g-WF-img}%
\isastmt{sgbb-g-WF-img}
\phantomsection\label{st:oOCKB-def}%
\isastmt{oOCKB-def}

\paragraph{Further facts named in the index.}\leavevmode\par
\phantomsection\label{st:lo4-not-Con0}%
\isastmt{lo4-not-Con0}
\phantomsection\label{st:tc0-found}%
\isastmt{tc0-found}
\phantomsection\label{st:tcs-set-all}%
\isastmt{tcs-set-all}
\phantomsection\label{st:tcs-set-all-cnf}%
\isastmt{tcs-set-all-cnf}

\subsection*{Index by statement}
For each numbered statement and each named passage of the paper, the Isabelle facts and
definitions behind it.  A name marked $^\circ$ is a locale, a locale assumption or a
constant, and a name
marked $^\ast$ is a fact that this appendix does not print; all other names
are printed in this appendix, at the page that the alphabetical index gives.

{\small\raggedright
\par\smallskip\noindent\hangindent=1.5em \S\ref{sec:intro}, the paragraphs ``What is new, and what is restated'' and ``Strength, in brief'': the facts of the \iga paper that the paragraphs cite: \isn{gi.gi\_ConPA}, \isn{rga.pa\_ChkPAr\_complete}, \isn{gi.gi\_ConPA\_relative}, \isn{itb.up\_itb\_not\_omega\_sound}, \isn{rga.sdt\_T1R\_eq\_giv}, \isn{sri\_tab\_rev.sgm\_gfix\_pg}, \isn{rga.sri\_tab\_re\_fin}, \isn{sri\_tab\_rev.sgm\_gfix\_halting\_undecided}, \isn{sgf\_hostv.sgf\_disj\_prop}, \isn{itb\_not\_proof\_grounded}.
\par\smallskip\noindent\hangindent=1.5em \S\ref{sec:bg}, the facts quoted about \iga: \isn{rga.gi\_goedel2\_ConIGA}, \isn{gi.gi\_not\_WF\_gamma0}, \isn{gi.gi\_acc\_iff\_below\_pw}.
\par\smallskip\noindent\hangindent=1.5em \S\ref{sec:rows}, rules (I) and (E) and the rule-implication: \isn{sri\_tab.sri\_F\_def}, \isn{sri\_tab.sri\_IBI}, \isn{sri\_tab.sri\_EI}, \isn{sri\_tab.sri\_I\_IB}.
\par\smallskip\noindent\hangindent=1.5em \S\ref{sec:offers}, the negation of a rule-implication: \isn{sri\_sound.sri\_ri\_not\_refuted}.
\par\smallskip\noindent\hangindent=1.5em Definition~\ref{def:package} (order package): \isn{sri\_ord}$^\circ$, \isn{sri\_ordv}$^\circ$, \isn{sri\_ordv\_axioms\_def}, \isn{rga.sri\_ordv\_num}, \isn{rga.sri\_ltR\_def}, \isn{rga.sri\_ltT\_def}, \isn{rga.sri\_acc\_def}, \isn{rga.sri\_accPhi\_def}.
\par\smallskip\noindent\hangindent=1.5em Definition~\ref{def:gd} (guarded term): \isn{sri\_gd}$^\circ$, \isn{rga.gd\_var}, \isn{rga.gd\_opr}, \isn{rga.gd\_all}, \isn{rga.gd\_inst}, \isn{rga.gd\_sp}, \isn{rga.gd\_lt}, \isn{rga.gd\_ltn}, \isn{rga.gd\_eq}, \isn{rga.gd\_eqs}, \isn{rga.gd\_eqn}, \isn{sri\_ok}.
\par\smallskip\noindent\hangindent=1.5em Definition~\ref{def:table} (table), with the examples of \S\ref{sec:tables}: \isn{sri\_tab}$^\circ$, \isn{sri\_tab\_axioms\_def}, \isn{ante\_gd}$^\circ$, \isn{ante\_acc}$^\circ$, \isn{rga.sgf\_pred\_tab}, \isn{rga.sct\_not\_gd}, \isn{rga.sgl\_ante0\_def}, \isn{rga.sgl\_tab}.
\par\smallskip\noindent\hangindent=1.5em Definition~\ref{def:host} (host): \isn{sri\_host.sri\_derives}$^\circ$, \isn{sri\_host.sri\_derives\_def}.
\par\smallskip\noindent\hangindent=1.5em \S\ref{sec:gfix}, the fixed-point rule and its grammar: \isn{sri\_tab.sgf\_gfixI}, \isn{sri\_tab.sgf\_pos\_ri}, \isn{sri\_tab.sgf\_pos\_nf}, \isn{sri\_tab.sgf\_pos\_app}, \isn{sri\_tab.sgf\_pos\_or}, \isn{sri\_tab.sgf\_pos\_not}, \isn{sri\_tab.sgf\_pos\_all}, \isn{sri\_tab.sgf\_neg\_nf}, \isn{sri\_tab.sgf\_neg\_or}, \isn{sri\_tab.sgf\_neg\_not}, \isn{sri\_tab.sgf\_neg\_all}, \isn{rga.sgf\_slot\_var}, \isn{rga.sgf\_slot\_0}, \isn{rga.sgf\_slot\_S}, \isn{sri\_tab.sgf\_pos\_noRI\_iff}, \isn{rga.sgv\_posP\_iff}, \isn{rga.sds\_pred\_body}.
\par\smallskip\noindent\hangindent=1.5em \S\ref{sec:eval}, the value clause~\eqref{eq:clause} and the level evaluation~\eqref{eq:level}: \isn{sri\_host.rko\_riT}, \isn{sri\_host.sri\_T\_def}, \isn{sri\_host.sri\_L\_def}, \isn{sri\_lex}$^\circ$, \isn{sri\_lev}$^\circ$, \isn{sri\_host.sri\_wstrue\_def}, \isn{sri\_host.sri\_owsjt\_def}.
\par\smallskip\noindent\hangindent=1.5em \Cref{thm:sound} (soundness and consistency): \isn{rga.sgf\_sound}, \isn{sgf\_hostv.sgf\_true\_iff}, \isn{sri\_sound.sri\_prf\_sound}, \isn{sri\_sound\_axioms\_def}, \isn{sgf\_hostv.sgf\_consistent}, \isn{sgf\_hostv.sgf\_consistent\_at}, \isn{sri\_host0.sri\_I\_sound}, \isn{sri\_hostv0.sri\_E\_sound}, \isn{sri\_hostv0.sri\_E\_step}.
\par\smallskip\noindent\hangindent=1.5em \Cref{lem:lvldown} (level-down): \isn{sri\_hostv.sri\_lvl\_down}, \isn{sri\_host.sri\_lvl\_up}, \isn{sri\_hostv.sri\_gd\_down}, \isn{sri\_hostv.sri\_level\_down}, \isn{sri\_hostv.sri\_acc\_conj}.
\par\smallskip\noindent\hangindent=1.5em \Cref{thm:complete} (completeness): \isn{sri\_host0.sri\_complete\_open}, \isn{sri\_hostv0.sri\_sound\_iff\_truths}.
\par\smallskip\noindent\hangindent=1.5em \Cref{cor:props} (disjunction, witness, read-back): \isn{sgf\_hostv.sgf\_disj\_prop}, \isn{sgf\_hostv.sgf\_not\_all\_witness}, \isn{sgf\_hostv.sgf\_ri\_iff}.
\par\smallskip\noindent\hangindent=1.5em \Cref{thm:empty} (the empty table): \isn{rga.sgv\_empty\_step}, \isn{rga.sgv\_iga\_incl\_tab}, \isn{rga.sgv\_empty\_iga}.
\par\smallskip\noindent\hangindent=1.5em Definition~\ref{def:pg} (proof-grounded host): \isn{rga.sgm\_pg}$^\circ$, \isn{rga.sgm\_pg\_def}, \isn{rga.sgm\_pg\_iff}, \isn{sri\_tab\_re}$^\circ$, \isn{sri\_tab\_re\_axioms\_def}, \isn{rga.sri\_tab\_re\_fin}.
\par\smallskip\noindent\hangindent=1.5em \Cref{thm:pg} (hosts are proof-grounded): \isn{sri\_tab\_rev.sgm\_gfix\_pg}, \isn{rga.sgd\_P0\_pg}, \isn{rga.sgd\_P0\_tab\_re}.
\par\smallskip\noindent\hangindent=1.5em \Cref{prop:re} (enumerable theorems, no bivalence): \isn{sri\_tab\_re.sgm\_gfix\_thms\_re}, \isn{rga.sgd\_P0\_thms\_re}, \isn{sri\_tab\_rev.sgm\_gfix\_halting\_undecided}, \isn{sri\_tab\_rev.sgm\_gfix\_no\_biv}, \isn{rga.sgd\_P0\_halting\_undecided}, \isn{rga.sgd\_P0\_no\_biv}, \isn{rga.sgd\_P0\_ati\_not\_admissible}.
\par\smallskip\noindent\hangindent=1.5em \Cref{thm:controls} (the controls): \isn{sri\_host.sct\_rows\_eq}, \isn{rga.sct\_derives\_def}, \isn{rga.sct\_ante\_def}, \isn{rga.sri\_ordv\_num}, \isn{rga.sct\_other\_conds}, \isn{rga.sct\_not\_gd}, \isn{rga.sct\_not\_tab}, \isn{rga.sct\_gd\_curry}, \isn{sca\_lt\_def}, \isn{rga.sca\_Q\_def}, \isn{rga.sca\_B\_def}, \isn{rga.sca\_body\_def}, \isn{rga.sca\_ante\_def}, \isn{rga.sca\_ordv}, \isn{sca\_not\_wf}, \isn{rga.sca\_other\_conds}, \isn{rga.sca\_gd}, \isn{rga.sca\_not\_acc}, \isn{rga.sca\_not\_tab}, \isn{rga.sca\_tab\_iff\_wf}, \isn{rga.sca\_yablo}, \isn{rga.sca\_aux\_tab}, \isn{rga.sca\_aux\_bot}, \isn{rga.sca\_aux\_not\_ordv}, \isn{rga.sca\_not\_tab\_sound}.
\par\smallskip\noindent\hangindent=1.5em \Cref{prop:strict} (a control for the slot premises): \isn{rga.scs\_curry}, \isn{rga.scs\_consistent}, \isn{rga.scs\_ante\_def}, \isn{rga.scs\_derives\_def}, \isn{rga.scs\_host}, \isn{rga.scs\_tab}, \isn{rga.scs\_sound}, \isn{rga.scs\_strict\_consistent}, \isn{rga.scs\_Y\_not\_N}, \isn{rga.scs\_C\_not\_derivable}, \isn{rga.scs\_conditional}.
\par\smallskip\noindent\hangindent=1.5em \Cref{prop:slotgram} (a control for the slot restriction of the grammar), with the facts and constants that \S\ref{app:pf-slotgram} cites: \isn{rga.sgfr\_contra}, \isn{rga.sgfr\_landed\_consistent}, \isn{sri\_tab.sgfR\_pos\_ri}, \isn{rga.sgfr\_Phi\_def}, \isn{rga.sgfr\_c\_def}, \isn{rga.sgfr\_pos\_relaxed}, \isn{rga.sgfr\_not\_pos\_landed}, \isn{rga.sgfr\_contra\_both}, \isn{sri\_host0.sgfr\_contra\_gen}, \isn{rga.scs\_tab}, \isn{sri\_tab.sgfR\_pos}$^\circ$, \isn{sri\_tab.sgfR\_neg}$^\circ$, \isn{sri\_tab.sgfR\_gfix}$^\circ$, \isn{sri\_tab.sgfR\_of\_sgf}, \isn{sri\_tab.sgfR\_of\_gfix}, \isn{rga.sgfr\_host}, \isn{rga.sgfr\_host\_both}, \isn{rga.sgfr\_landed\_sound}, \isn{sri\_host0.sgfr\_N\_of\_neg}.
\par\smallskip\noindent\hangindent=1.5em \Cref{thm:veblen} (the Veblen order) and its proof idea: \isn{rga.sgv\_separation}, \isn{rga.sgv\_tables\_separation}, \isn{rga.sgv\_T1\_WF}, \isn{gi.gi\_not\_WF\_gamma0}, \isn{sgv\_exG.sgv\_WF\_gamma0}, \isn{sgf\_hostG.sgv\_Lgen}, \isn{sgv\_exG.sgv\_giv\_incl}, \isn{rga.sgv\_ante\_def}, \isn{rga.vAcc\_def}, \isn{rga.trmWF\_def}, \isn{rga.trmNatD\_def}.
\par\smallskip\noindent\hangindent=1.5em \Cref{thm:four}, part~1 ($\ltbh$): \isn{rga.sgs\_separation\_bh}, \isn{sgb\_ex.sgb\_WF\_bh}, \isn{rga.sgb\_T\_WF}, \isn{gi.sgs\_not\_WF\_bOpC}, \isn{rga.sgb\_ante\_def}, \isn{rga.sgb\_ar\_def}.
\par\smallskip\noindent\hangindent=1.5em \Cref{thm:four}, part~2 ($\ltk k$): \isn{rga.sgs\_separation\_otk}, \isn{sgo\_ex.sgo\_WF\_otk}, \isn{rga.sgu\_WF\_otk}, \isn{gi.sgs\_not\_WF\_oOpCK}, \isn{sgo\_M}, \isn{rga.rku\_E\_def}, \isn{rga.rku\_T\_def}, \isn{rga.rku\_ar\_def}, \isn{rga.rku\_lv\_def}, \isn{rga.rku\_ante\_def}.
\par\smallskip\noindent\hangindent=1.5em \Cref{thm:four}, part~3 ($\ltw$): \isn{rga.sgs\_separation\_omega}, \isn{rga.sgl\_WF\_omega\_tab}, \isn{gi.sgs\_not\_WF\_oOpC}, \isn{rga.sgl\_tab}, \isn{rga.sgl\_not\_old}, \isn{rga.sgl\_ante0\_def}, \isn{rga.sgl\_ar0\_def}, \isn{rga.sgl\_rk0\_def}.
\par\smallskip\noindent\hangindent=1.5em \Cref{thm:four}, part~4 ($\ltq$): \isn{rga.sgs\_separation\_q}, \isn{rga.sgs\_separation\_acc\_q}, \isn{rga.sgq\_acc\_all}, \isn{rga.sgcw\_WF\_q}, \isn{gi.sgs\_not\_acc\_sgq}, \isn{gi.sgs\_not\_WF\_sgq}, \isn{rga.sgs\_rel\_sgq}, \isn{rga.sgq\_wf}, \isn{rga.sgq\_wf\_terms}, \isn{otq\_wf\_cnt}, \isn{rga.sgq\_ante0\_def}.
\par\smallskip\noindent\hangindent=1.5em \Cref{prop:bh1} (the level-$1$ sentences at $\Tbh$): \isn{rga.sgb\_T\_WF\_ot1}, \isn{rga.sgb\_T\_B87\_lit1}, \isn{sgb\_ex.sgbb\_WF\_ot1}, \isn{sgb\_ex.sgb\_B87\_lit1}, \isn{rga.sgbb\_transport}, \isn{rga.sgbb\_lt}, \isn{rga.sgbb\_cnt}, \isn{rga.sgbb\_val}, \isn{rga.sgbb\_gb}, \isn{gcalc\_gfix.sgbb\_g\_WF\_img}, \isn{rga.oOCKB\_def}, \isn{sgb\_ex.sgb\_WF\_bh}, \isn{sgf\_host.sgc\_B87\_lit\_T}, \isn{rga.sgc\_B87\_lit\_univ}.
\par\smallskip\noindent\hangindent=1.5em \Cref{thm:four}, the proof idea for the parts about \iga: \isn{gi.gi\_not\_WF\_of\_emb}, \isn{rga.sgcw\_WF\_of\_acc}.
\par\smallskip\noindent\hangindent=1.5em \Cref{thm:conIGA} (\iga's consistency sentence): \isn{rga.c3\_T\_ConIGA}, \isn{rga.c3\_separation}, \isn{c3\_ex.c3\_ConIGA}, \isn{rga.gi\_goedel2\_ConIGA}, \isn{rga.c3\_sound}, \isn{rga.c3\_consistent}, \isn{rga.c3\_IGA\_consistent\_via\_ConIGA}, \isn{rga.c3\_ante\_def}, \isn{rga.c3\_ar\_def}, \isn{rga.ConIGA\_def}, \isn{rga.cEq01\_def}, \isn{rga.trmTr\_def}, \isn{rga.HypT\_def}.
\par\smallskip\noindent\hangindent=1.5em \Cref{prop:rfn} (a reflection sentence for \iga): \isn{rga.c3\_T\_Rfn}, \isn{rga.c3\_Rfn\_sep}, \isn{c3\_exG.c3\_Rfn}, \isn{rga.c3\_ConIGA\_of\_Rfn}, \isn{rga.c3\_Rfn\_not\_iga}, \isn{rga.c3Rfn\_def}, \isn{rga.c3RfnI\_def}, \isn{rga.iChkD\_def}, \isn{rga.fcw\_tblWG\_IGA}, \isn{rga.gi\_goedel2\_ConIGA}, \isn{rga.c3\_root\_preG}.
\par\smallskip\noindent\hangindent=1.5em \Cref{lem:faithful} (the checker is faithful): \isn{sri\_tab\_re.c3x\_hostLg\_faithful\_fin}.
\par\smallskip\noindent\hangindent=1.5em \Cref{thm:g2} (second incompleteness at finite tables) and the theorem behind it: \isn{sri\_tab\_re.hg2\_goedel2\_fin}, \isn{g2t.hg2\_goedel2}, \isn{sri\_tab\_re.hg2\_goedel2\_host}, \isn{c3x\_ix}$^\circ$, \isn{sri\_tab.c3x\_ix\_fin}, \isn{sri\_tab\_rev.hgt\_goedel2\_ix}, \isn{sri\_tab\_re.hgt\_ix\_ex}, \isn{sri\_tab\_rev.hgt\_goedel2\_tab}.
\par\smallskip\noindent\hangindent=1.5em \Cref{thm:family} (a family of tables): \isn{rga.stw\_step}, \isn{rga.stw\_goedel2}, \isn{rga.stw\_pair}, \isn{rga.stw\_incl}, \isn{rga.stw\_incl\_entails}, \isn{rga.stw\_incl\_le}, \isn{rga.stw\_faithful}, \isn{rga.stw\_consistent}, \isn{rga.stw\_T\_0}, \isn{c3x\_cnvG.cvg\_transfer}, \isn{stwS}, \isn{rga.stwT\_def}, \isn{rga.stwE\_def}, \isn{rga.stwAr\_def}, \isn{rga.stwLv\_def}, \isn{rga.stwAnte\_def}, \isn{rga.c3xPhi\_def}, \isn{rga.c3xTr\_def}.
\par\smallskip\noindent\hangindent=1.5em \S\ref{sec:family}, the union table: \isn{rga.stuE\_def}, \isn{rga.stu\_E\_Union}, \isn{rga.stu\_tab\_lv}, \isn{rga.stu\_tab}, \isn{rga.stu\_sound}, \isn{rga.stu\_consistent}, \isn{rga.stu\_incl}, \isn{rga.stu\_incl\_entails}, \isn{rga.stu\_step}, \isn{rga.stu\_pair}, \isn{sri\_tab\_re.hg2\_goedel2\_host}.
\par\smallskip\noindent\hangindent=1.5em The level table of \S\ref{sec:level} and its bounds: \isn{rga.lvn\_tab}, \isn{rga.lvnAnte\_def}, \isn{rga.lvnAr\_def}, \isn{rga.lvnLv\_def}, \isn{rga.lvnKU\_def}, \isn{rga.lvnKH\_def}, \isn{rga.lvnTO\_def}, \isn{rga.lvnG\_def}, \isn{rga.lvnB\_def}, \isn{rga.lvnL\_def}, \isn{rga.lvnCon\_def}, \isn{rga.c3xF\_def}, \isn{rga.lvpCT\_def}.
\par\smallskip\noindent\hangindent=1.5em \Cref{lem:lvn} (the bounded hosts): \isn{rga.lvn\_faithful}, \isn{rga.lvn\_consistent}.
\par\smallskip\noindent\hangindent=1.5em Definition~\ref{def:admits} and \cref{lem:admits} (bounds that admit introduction): \isn{rga.lvnOK\_def}, \isn{rga.lvp\_Con}, \isn{rga.lvnOK\_empty}, \isn{rga.lvnOK\_B}, \isn{rga.lvbd\_OK\_iff}, \isn{rga.lvbd\_not\_OK\_Suc}, \isn{rga.lvn\_L0}.
\par\smallskip\noindent\hangindent=1.5em \Cref{rem:bound} (earlier statements at a bound list): \isn{sgf\_hostv.sgf\_consistent\_at}, \isn{sri\_host.sri\_entails\_sub0}, \isn{rga.sgv\_iga\_incl\_tab}, \isn{sri\_sound.sri\_ent\_sound\_at}, \isn{sri\_hostv.sri\_lvl\_down}, \isn{sri\_tab.sri\_IBI}.
\par\smallskip\noindent\hangindent=1.5em \Cref{thm:lane} (consistency sentences along the bounds): \isn{rga.lvn\_cross\_iff}, \isn{rga.lvp\_Con0}, \isn{rga.lvn\_cross}, \isn{rga.lvn\_cross\_not}, \isn{rga.lvn\_cross\_pair}, \isn{rga.lvp\_pair}, \isn{rga.lvn\_goedel2}, \isn{rga.lvn\_incl\_le}, \isn{rga.lvn\_incl\_unres}, \isn{rga.lvn\_tab}, \isn{sri\_tab\_re.hg2\_goedel2\_fin}, \isn{rga.lo4\_not\_Con0}.
\par\smallskip\noindent\hangindent=1.5em The order of the codes, the comparison as a parameter and the table at the notation order (\S\ref{sec:lanecnf}): \isn{rga.sri\_cnfP\_def}, \isn{rga.sri\_cnf\_lt\_def}, \isn{rga.sri\_cnfR\_def}, \isn{rga.sri\_cnf\_lt\_zero}, \isn{rga.sri\_cnf\_lt\_irrefl}, \isn{rga.lcd\_two\_noncode}, \isn{rga.lcd\_two\_nothing\_below}, \isn{rga.lcd\_fin\_lt\_om}, \isn{rga.lcd\_om\_lt\_om1}, \isn{lvg0}$^\circ$, \isn{lvg}$^\circ$, \isn{lvgb}$^\circ$, \isn{lvg0\_def}, \isn{lvg\_def}, \isn{lvg\_axioms\_def}, \isn{lvgb\_def}, \isn{lvgb\_axioms\_def}, \isn{rga.lvgAccLaw\_def}, \isn{rga.lvgB\_def}, \isn{rga.lvgCon\_def}, \isn{rga.lvgOK\_def}, \isn{rga.lvg0\_num}, \isn{rga.lvg\_num}, \isn{rga.lvgb\_num}, \isn{rga.lvgAccLaw\_num}, \isn{rga.lvnL\_lvg}, \isn{rga.lvnCon\_lvg}, \isn{rga.lcd\_lvg0}, \isn{rga.lcd\_lvg}, \isn{rga.lcd\_lvgb}, \isn{rga.lcd\_accLaw}, \isn{rga.lcd\_tab}, \isn{rga.sri\_cnf\_ordv}, \isn{rga.lcd\_faithful}, \isn{rga.lcd\_consistent}.
\par\smallskip\noindent\hangindent=1.5em \Cref{thm:lanecnf} (consistency sentences along the notation order) and its proof idea: \isn{rga.lcx\_cross\_iff}, \isn{rga.lcd\_Con0}, \isn{rga.lcx\_cross\_pair}, \isn{rga.lcx\_cnf\_cross}, \isn{rga.lcx\_cnf\_cross\_not}, \isn{rga.lcd\_not\_Con}, \isn{lvg.lcx\_cross}, \isn{rga.lcx\_cnf\_NI}.
\par\smallskip\noindent\hangindent=1.5em \S\ref{sec:lanecnf}, the inclusion between bounds, the codes of $\omega$ and $\omega+1$, and accessibility along the order: \isn{rga.lcd\_incl\_le}, \isn{rga.lcd\_incl\_om\_om1}, \isn{rga.lcx\_cross\_pair\_fin\_om}, \isn{rga.lcx\_cross\_pair\_om\_om1}, \isn{rga.lcx\_cross\_pair\_faithful}, \isn{rga.lcd\_fire\_om1}, \isn{rga.lcd\_om\_no\_bnd}, \isn{rga.lcd\_accLaw}, \isn{sgf\_host.sgc\_acc\_cnf}, \isn{lvg0.lbm\_skelg}, \isn{lvg0.lcx\_incl}, \isn{rga.lcd\_SinB\_B}, \isn{rga.lcd\_SoutB\_B}, \isn{rga.lcd\_proper\_om\_om1}, \isn{rga.lcd\_proper\_om\_om1\_set}, \isn{rga.lcd\_ind}, \isn{lvg0.lcz\_indg}.
\par\smallskip\noindent\hangindent=1.5em \Cref{prop:classmem} (a lower level class is a member of a higher one), with the definitions before it and the instances after it: \isn{lvg.tcm\_mem}, \isn{rga.tcm\_mem\_num}, \isn{rga.tcm\_mem\_cnf}, \isn{rga.tcm\_mem\_om}, \isn{rga.tcm\_mem\_fin\_om}, \isn{rga.tcm\_mem\_om\_om1}, \isn{rga.tc0\_tc\_def}, \isn{rga.tc0\_W\_def}, \isn{rga.tc0\_cS\_def}, \isn{rga.tc0\_Set\_def}, \isn{rga.tc0\_Phi0\_def}, \isn{rga.tc0\_B\_def}, \isn{rga.tc0\_M\_def}, \isn{rga.lvgAnte\_def}, \isn{c3x\_trc.tc0\_tin\_cxc}, \isn{lvg0.lcx\_incl}.
\par\smallskip\noindent\hangindent=1.5em \Cref{prop:classall} (one sentence of the host over the lower level), with the guarded form and the reading after it: \isn{lvg.tcs\_mem\_all}, \isn{rga.tcs\_mem\_all\_om}, \isn{lvg.tcs\_mem\_allG}, \isn{rga.tcs\_mem\_all\_omV}, \isn{rga.tcs\_noncode\_lt\_om}.
\par\smallskip\noindent\hangindent=1.5em \Cref{prop:classset} (the set predicate and foundation at the level classes), with the instances, the control and the remark after it: \isn{lvg.tc0\_V\_laneg}, \isn{lvg.tc0\_V\_foundg}, \isn{lvg.tcs\_self\_bot}, \isn{rga.tc0\_bot\_def}, \isn{rga.tc0\_V\_lane}, \isn{rga.tc0\_V\_found}, \isn{rga.tcs\_set\_cnf}, \isn{rga.tcs\_set\_om}, \isn{rga.tcs\_set\_om1}, \isn{rga.tcs\_found\_om}, \isn{rga.tc0\_y2\_def}, \isn{rga.tcs\_y2\_not\_set\_cnf}, \isn{rga.tcs\_y2\_underiv}, \isn{lvg.tcs\_down}, \isn{rga.tcs\_down\_num}, \isn{rga.tcs\_down\_cnf}, \isn{rga.tcs\_down\_fin\_om}, \isn{rga.tcs\_down\_om\_om1}, \isn{lvg.tc0\_tout\_setg}, \isn{c3x\_tr.tc0\_found}, \isn{rga.lcd\_consistent0}, \isn{lvg.tcs\_set\_all}, \isn{rga.tcs\_set\_all\_cnf}.
\par\smallskip\noindent\hangindent=1.5em \Cref{thm:open} (truth-in and truth-out): \isn{rga.lvw\_Sin}, \isn{rga.lvw\_Sout}, \isn{rga.lvw\_SinS\_def}, \isn{rga.lvw\_SoutS\_def}, \isn{rga.lvw\_GP\_def}, \isn{rga.lvw\_FI\_def}, \isn{rga.lvw\_FO\_def}, \isn{rga.lcd\_Sin}, \isn{rga.lcd\_Sout}.
\par\smallskip\noindent\hangindent=1.5em \Cref{prop:openB} (bounded forms): \isn{rga.lvw\_SinB}, \isn{rga.lvw\_SoutB}, \isn{rga.lvw\_SinB\_B}, \isn{rga.lvw\_SoutB\_B}, \isn{rga.lvbd\_SinB\_of\_S}, \isn{rga.lvbd\_SoutB\_of\_S}, \isn{rga.lvw\_SinBS\_def}, \isn{rga.lvw\_SoutBS\_def}.
\par\smallskip\noindent\hangindent=1.5em Definition~\ref{def:decides} (deciding a table; restricted host): \isn{sdt\_tab}$^\circ$, \isn{sdt\_tab\_axioms\_def}, \isn{sdt\_decided}$^\circ$, \isn{sri\_tab.sdt\_decided\_def}, \isn{sdt\_decidedW}$^\circ$, \isn{sri\_tab.sdt\_decidedW\_def}, \isn{sri\_tab.sdt\_decidedW\_of\_decided}, \isn{sri\_tab.sdt\_gfixRI}, \isn{sri\_tab.sgf\_pos\_noRI\_iff}, \isn{sdt\_hostR.sdt\_hostR\_incl\_full}, \isn{rga.sds\_pred\_tab}, \isn{rga.sdt\_tab\_vacc}, \isn{rga.sdt\_tab\_c3}, \isn{rga.sds\_pred\_decided\_iga}.
\par\smallskip\noindent\hangindent=1.5em \Cref{thm:decided} (decided antecedents): \isn{rga.sdt\_iga\_eqR}, \isn{rga.sdt\_iga\_eqRW}, \isn{rga.sdt\_embedR\_iga\_langW}, \isn{rga.sdt\_iga\_incl\_tabR}, \isn{rga.sds\_pred\_iga\_eqRW}.
\par\smallskip\noindent\hangindent=1.5em \Cref{cor:notdecided} (two tables that \iga does not decide): \isn{rga.sdt\_vacc\_table\_not\_decided}, \isn{rga.sdt\_c3\_table\_not\_decided}, \isn{rga.sdt\_vacc\_table\_not\_decidedW\_sep}, \isn{rga.sdt\_c3\_table\_not\_decidedW}, \isn{rga.sdt\_not\_decided\_of\_sep}, \isn{rga.sdt\_T1R\_WF}, \isn{rga.sdt\_c3R\_ConIGA}, \isn{rga.sdt\_separationR}, \isn{rga.sdt\_separationC3R}, \isn{gi.gi\_not\_WF\_gamma0}, \isn{rga.gi\_goedel2\_ConIGA}.
\par\smallskip\noindent\hangindent=1.5em \Cref{thm:eqgiv} (the restricted host and bivalence): \isn{rga.sdt\_T1R\_eq\_giv}, \isn{rga.sdt\_c3R\_itb}, \isn{gi.sdt\_vacc\_not\_decided}.
\par\smallskip\noindent\hangindent=1.5em \Cref{thm:saturated} (the saturated case) and the examples after it: \isn{rga.sds\_iga\_eq}, \isn{rga.sds\_localize}, \isn{rga.sds\_sat\_iga}, \isn{sds\_satA}, \isn{sri\_tab.sds\_satS\_def}, \isn{sds\_N}, \isn{sri\_tab.sds\_usub\_def}, \isn{sds\_host.sds\_derives\_def}, \isn{sds\_host.sds\_derivesR\_def}, \isn{rga.sds\_pred\_tab}, \isn{rga.sds\_pred\_decided\_iga}, \isn{rga.sdt\_tab\_tiny}, \isn{rga.sdt\_tiny\_decided\_iga}, \isn{rga.sds\_pred\_iga\_eq}, \isn{rga.sds\_tiny\_iga\_eq}, \isn{rga.sds\_pred\_ctl}, \isn{rga.sds\_pred\_body}.
\par\smallskip\noindent\hangindent=1.5em \Cref{thm:ctable} (the consolidated table): \isn{rga.sc\_tab}, \isn{rga.sc\_sound}, \isn{rga.sc\_consistent}, \isn{rga.sc\_extension}, \isn{rga.n2pr\_sc\_good}, \isn{rga.sc\_E\_def}, \isn{rga.sc\_ar\_def}, \isn{rga.sc\_rk\_def}, \isn{rga.sc\_ante\_def}, \isn{rga.sc\_A0\_def}, \isn{rga.sc\_P0\_def}.
\par\smallskip\noindent\hangindent=1.5em \Cref{thm:cderive} (sentences derived at the consolidated table): \isn{rga.scc\_ConIGA}, \isn{rga.scq\_acc\_all}, \isn{rga.scl\_WF\_gamma0}, \isn{rga.scl\_WF\_bh}, \isn{rga.scl\_WF\_otk}, \isn{rga.scl\_WF\_omega\_P0}, \isn{rga.scc\_separation}, \isn{rga.sgsc\_WF}, \isn{rga.sgsc\_separation}, \isn{rga.sgcw\_B87W\_sc}, \isn{rga.hgt\_rku\_goedel2}, \isn{rga.hgt\_P0\_goedel2}, \isn{rga.hgt\_Q\_goedel2}.
\par\smallskip\noindent\hangindent=1.5em \Cref{prop:scan} (the obligation for a table without self-mention): \isn{rga.sri\_tab\_scanI}.
\par\smallskip\noindent\hangindent=1.5em \Cref{prop:kit} (derived rules for $W$): \isn{sgf\_ex}$^\circ$, \isn{sgf\_ex.sgr\_acc\_ind}, \isn{sgf\_ex.sgr\_BdE0}, \isn{sgf\_ex.sgr\_RI\_to\_D}, \isn{sgf\_ex.sgr\_D\_to\_RI}, \isn{sgf\_ex.sgf\_acc\_ir\_gfix}.
\par\smallskip\noindent\hangindent=1.5em \S\ref{sec:worked}, the worked example with Derivations A and B: \isn{rga.sgf\_pred\_tab}, \isn{rga.sgf\_pred}, \isn{sgf\_ex.sgf\_acc\_W\_intro}, \isn{sgf\_ex.sgf\_acc\_W\_zero}, \isn{sgf\_ex.sgf\_acc\_W\_suc}, \isn{sgf\_ex.sgf\_acc\_W\_all}, \isn{rga.sgfpred\_W\_all}, \isn{sgf\_ex.sgf\_acc\_TI}, \isn{sgf\_ex.sgf\_acc\_C\_step}, \isn{sgf\_ex.sgf\_acc\_no\_self\_succ}, \isn{rga.sgfpred\_no\_self\_succ}, \isn{rga.sgr\_predR\_def}, \isn{rga.sgr\_pred\_W\_iff\_acc}, \isn{rga.sgr\_pred\_acc\_all}, \isn{gi.gi\_WF\_omega}.
\par\smallskip\noindent\hangindent=1.5em \S\ref{sec:cmp-other}, paragraph ``Sentences that a classical theory proves'': \isn{sri\_tab\_rev.sgm\_gfix\_halting\_undecided}, \isn{sgf\_hostv.sgf\_disj\_prop}.
\par\smallskip\noindent\hangindent=1.5em \S\ref{sec:cmp-how}, paragraph ``How a comparison is made'' (the classical reading in HOL): \isn{rga.sgv\_T1\_wf\_vOp}, \isn{rga.sgq\_wf}, \isn{otq\_wf\_cnt}, \isn{rga.sgq\_ordv}.
\par\smallskip\noindent\hangindent=1.5em \Cref{prop:calib} (no infinite descent; consistency from a reduction): \isn{sgf\_host.sgc\_GTI\_of\_WF}, \isn{sgf\_host.sgc\_ConOf\_of\_gentzen}, \isn{sgf\_host.sgc\_ConRGA\_of\_gentzen}, \isn{sgf\_host.sgc\_B87\_T}.
\par\smallskip\noindent\hangindent=1.5em \S\ref{sec:cmp-term} on the termination sentences of Buchholz 1987: \isn{rga.sgc\_B87\_lit\_univ}, \isn{sgo\_ex.sgc\_B87\_lit\_otk}, \isn{rga.sgcw\_B87W}, \isn{rga.sgc\_B87\_uni}, \isn{rga.sgc\_B87\_uni\_union}, \isn{rga.scl\_B87\_uni}, \isn{rga.sgcUni\_def}, \isn{rga.b87c\_matrix}, \isn{rga.b87c\_bound}, \isn{rga.b87c\_not\_thm40}, \isn{rga.b87cw\_matrix}, \isn{rga.b87c\_boundW}, \isn{rga.b87c\_not\_thm40W}, \isn{rga.b87c\_bound\_uni}, \isn{rga.b87c\_not\_thm40\_uni}.
\par\smallskip\noindent\hangindent=1.5em \Cref{thm:b87} (Theorem~4.0 of Buchholz 1987 for the derivability predicates), with the predicates, their controls and the uniform sentence (\S\ref{sec:cmp-term}, \S\ref{sec:cmp-rows}; in full in \S\ref{app:cmp-prv}): \isn{idv\_shift}, \isn{idv\_opwf}$^\circ$, \isn{idv\_LID}$^\circ$, \isn{idv\_pl1}$^\circ$, \isn{idv\_ax}$^\circ$, \isn{idv\_prv}$^\circ$, \isn{idu\_prv}$^\circ$, \isn{idv\_prv\_mono}, \isn{idv\_prv\_Tot}, \isn{idv\_thm40}, \isn{idv\_not\_B87}, \isn{idv\_prv\_sent\_ctrl}, \isn{idv\_prv\_consistent}, \isn{idv\_prv\_ctrl}, \isn{idv\_pl1\_sound}, \isn{idu\_not\_B87U}, \isn{idv\_prv\_inst}, \isn{idv\_pair}, \isn{idw\_ax}, \isn{idw\_prv}$^\circ$, \isn{idw\_thm40}, \isn{idw\_shift}, \isn{idw\_not\_B87W}, \isn{idw\_not\_B87W\_idu}, \isn{idw\_prv\_of\_idu}, \isn{idw\_prv\_sent\_ctrl}, \isn{idw\_prv\_consistent}, \isn{idw\_prv\_ctrl}.
\par\smallskip\noindent\hangindent=1.5em \S\ref{sec:cmp-term}, paragraph ``The earlier development at level~1'' (in full in \S\ref{app:cmp-id1-arg}): \isn{id1\_prv}$^\circ$, \isn{id1\_pl1}$^\circ$, \isn{id1\_ax}$^\circ$, \isn{id1\_thm40}, \isn{id1\_not\_B87}, \isn{id1\_B87\_shift}, \isn{id1\_prv\_consistent}, \isn{id1\_prv\_sent\_ctrl}, \isn{id1\_prv\_ctrl}, \isn{id1\_pl1\_sound}.
\par\smallskip\noindent\hangindent=1.5em \S\ref{sec:cmp-con} on the consistency sentences: \isn{rga.gi\_goedel2\_ConIGA}, \isn{rga.c3\_T\_ConIGA}, \isn{gi.gi\_ConPA\_relative}.
\par\smallskip\noindent\hangindent=1.5em \S\ref{sec:cmp-wfv} on $\WF(\ltv)$: \isn{rga.veb\_denote}, \isn{vpc\_tr\_bij}, \isn{vpc\_valid\_iff\_nf}, \isn{vpc\_lt\_tr}, \isn{vpc\_lt}, \isn{vpc\_nf}, \isn{vpc\_mk}, \isn{vpc\_sum}, \isn{vpc\_tr\_def}, \isn{vpc\_probe}, \isn{vpc\_phi\_cmp}.
\par\smallskip\noindent\hangindent=1.5em \S\ref{sec:cmp-wfk} on $\WF(\ltbh)$ and $\WF(\ltk k)$: \isn{otw\_bridge\_k}, \isn{rga.otw\_row\_otk}, \isn{ot\_rd\_iso}, \isn{otw\_seg\_cnk}, \isn{rga.sgu\_WF\_otk}, \isn{rga.sgb\_T\_WF}, \isn{rga.pr2fi\_sgcLtIdx}, \isn{rga.b87c\_nodesc\_iff}, \isn{rga.b87c\_bound\_desc}, \isn{rga.oOp\_bh\_bridge}.
\par\smallskip\noindent\hangindent=1.5em \S\ref{sec:cmp-wfk}, the comparison through the predicates: \isn{idv\_W}, \isn{idv\_not\_desc}, \isn{idv\_not\_TI\_lv}, \isn{idv\_TI\_k\_B87}, \isn{idv\_Lbh\_rel}, \isn{idv\_bh\_desc}, \isn{idv\_TIbh\_B87}, \isn{idv\_not\_TIbh1}.
\par\smallskip\noindent\hangindent=1.5em \S\ref{sec:cmp-wfw} on $\WF(\ltw)$: \isn{otw\_bridge\_omega}, \isn{rga.otw\_row\_omega}, \isn{rga.sgl\_WF\_omega\_tab}, \isn{rga.pr2fi\_sgcLtUIdx}, \isn{rga.b87c\_nodescU\_iff}, \isn{rga.b87c\_bound\_descU}.
\par\smallskip\noindent\hangindent=1.5em \S\ref{sec:cmp-wfw}, the comparison through the predicate of the union: \isn{idu\_W}, \isn{idu\_not\_descU}, \isn{idu\_not\_TI\_U}.
\par\smallskip\noindent\hangindent=1.5em \S\ref{sec:cmp-wfq} on $\WF(\ltq)$: \isn{rga.sgcw\_B87W}, \isn{sgf\_host.sgcw\_lit\_of\_accT}, \isn{rga.sgcWLit\_def}, \isn{rga.b87c\_not\_thm40W}, \isn{rga.b87cw\_matrix}, \isn{idw\_Rq\_def}, \isn{idw\_Rq\_sgq}, \isn{idw\_Sq\_def}, \isn{idw\_Sq\_val}, \isn{rga.sgcw\_od\_read}, \isn{rga.b87cw\_lt\_read}, \isn{rga.b87cw\_nodesc\_iff}, \isn{idw\_ND\_q\_iff}, \isn{rga.b87cw\_bound\_desc}, \isn{idw\_not\_descW}, \isn{idw\_thmW}, \isn{idw\_not\_TI\_q}, \isn{idw\_not\_descW\_idu}, \isn{idw\_not\_TI\_q\_idu}, \isn{b87w\_embw\_lt}, \isn{otq\_wf\_cnt}, \isn{bwe\_emb}, \isn{bwe\_down}, \isn{bwe\_top0\_seg}, \isn{bwe\_c\_def}, \isn{rga.bwe\_code\_emb}, \isn{rga.bwe\_fld\_rd}, \isn{rga.bwe\_fld\_iso}, \isn{rga.bwe\_out}, \isn{rga.bwe\_not\_below0}.
\par\smallskip\noindent\hangindent=1.5em \S\ref{sec:cmp-term}, paragraph ``What the theorem does not state'' (the truth of the sentences): \isn{b87\_terminates}, \isn{b87w\_terminates}, \isn{rga.sgcw\_rd}.
\par\smallskip\noindent\hangindent=1.5em \S\ref{sec:cmp-upper}, the finite tables for $\ltk k$: \isn{rga.sgk\_WF\_otk}, \isn{rga.sgk\_B87\_lit}.
\par\smallskip\noindent\hangindent=1.5em \S\ref{sec:tables}, the parity table (the transcription of the ground-stratification counterexample), with part~1 of \cref{prop:indrule} and the fact cited in \S\ref{sec:related}: \isn{rga.sgst\_body\_def}, \isn{rga.sgst\_ante\_def}, \isn{rga.sgst\_tab}, \isn{rga.sgst\_gd}, \isn{rga.sgst\_sound}, \isn{rga.sgst\_sound\_gfix}, \isn{rga.sgst\_consistent}, \isn{rga.sgst\_consistent\_gfix}, \isn{rga.sgst\_F0\_bot}, \isn{rga.sgst\_F1}, \isn{rga.sgsi\_odd\_F}, \isn{rga.sgsi\_even\_bot}, \isn{rga.sgst\_not\_from\_F1\_gfix}, \isn{rga.sgst\_not\_from\_F1\_noX}.
\par\smallskip\noindent\hangindent=1.5em \Cref{prop:indrule} (an induction rule for a table constant): the rule and the extended hosts: \isn{sri\_tab.sgsi\_indI}, \isn{rga.sgsi\_bodyS\_def}, \isn{rga.sgsi\_anteS\_def}, \isn{rga.sgsi\_ante\_inst}, \isn{rga.sgsi\_Xg\_def}, \isn{rga.sgsi\_Xn\_def}, \isn{rga.sgsi\_rows\_g}, \isn{rga.sgsi\_rows\_n}.
\par\smallskip\noindent\hangindent=1.5em \Cref{prop:indrule}, part~3: the derivations of $0=1$ in the extended hosts: \isn{rga.sgsi\_S\_def}, \isn{rga.sgsi\_S0\_def}, \isn{sri\_host.sgsi\_closure}, \isn{sri\_host.sgsi\_closure0}, \isn{rga.sgsi\_from\_F1}, \isn{rga.sgsi\_from\_F1\_noX}, \isn{rga.sgsi\_ext\_bot}, \isn{rga.sgsi\_ext\_bot\_noX}, \isn{rga.sgsi\_ext\_bot\_noE}, \isn{rga.sgsi\_ext\_bot\_noE\_noX}.
\par\smallskip\noindent\hangindent=1.5em \Cref{prop:indrule}, parts~2 and~4, and \S\ref{sec:indrule}: the numerals; not admissible in the hosts; the clause as an equation: \isn{rga.sgsi\_not\_admissible\_gfix}, \isn{rga.sgsi\_not\_admissible\_noX}, \isn{rga.sgsi\_ent\_differ}, \isn{rga.sgsi\_ent\_differ\_noX}, \isn{rga.sgsi\_F\_set\_odd}, \isn{rga.sgsi\_F\_set\_odd\_noX}, \isn{rga.sgsi\_bot\_iff\_even}, \isn{sgsiB\_def}, \isn{sgsi\_unfold\_unique}, \isn{sgsi\_B\_antitone}, \isn{sgsi\_prefix\_not1}.
\par\smallskip\noindent\hangindent=1.5em \S\ref{sec:indrule}, the table with the self-mention under a negation: \isn{rga.sgsi\_ntab}, \isn{rga.sgsi\_nconsistent}, \isn{rga.sgsi\_nconsistent\_gfix}.
\par\smallskip\noindent\hangindent=1.5em Appendix~\ref{app:mech}, the two facts from \rga's completeness for closed computations: \isn{rga.cmp\_eq\_num}, \isn{rga.iWft\_closed}.
\par\smallskip\noindent\hangindent=1.5em Appendix~\ref{app:hydra} (the hydra readings): \isn{rga.bzw\_uniG}, \isn{rga.bzw\_lit\_of\_uniG}, \isn{rga.bzw\_uniG\_sc}, \isn{rga.bzw\_uniG\_reading\_dec}, \isn{rga.bzw\_uniG\_reading}, \isn{rga.bzw\_uniG\_reading\_tree}, \isn{rga.bzw\_unguarded}, \isn{rga.bzw\_instance}, \isn{bzw\_valid\_terminates}, \isn{b87w\_valid\_terminates}, \isn{rga.bzwUniG\_def}.
\par\smallskip\noindent\hangindent=1.5em The proof appendix, Appendix~\ref{app:pf-sound} and Appendix~\ref{app:pf-complete}: further facts cited in the proofs: \isn{rga.sri\_sound\_noX}, \isn{rga.sri\_gd\_ok}, \isn{rga.sri\_host\_scanI}, \isn{sri\_sound.sri\_consistent}, \isn{sri\_sound.sri\_provable\_true}, \isn{sri\_host0.sri\_ir\_I}.
\par\smallskip\noindent\hangindent=1.5em The proof appendix, Appendix~\ref{app:s4-top}: further facts cited in the proofs: \isn{rga.sri\_host\_empty}, \isn{rga.sgd\_tab\_re}, \isn{rga.sgd\_P0\_tab\_rev}, \isn{rga.cert\_sem\_gap}, \isn{rga.sri\_tab\_lvI}, \isn{sri\_host.sri\_empty\_derives}, \isn{sri\_host.sgv\_gcalc}, \isn{sgf\_host.sgv\_e0\_pos}, \isn{sgf\_host.sgv\_e0\_step\_gi}, \isn{sgf\_host.sgv\_e0\_step\_rev}, \isn{sgf\_host.sgf\_ir\_gfix}, \isn{sgf\_hostG.sgv\_iga\_incl}, \isn{sgf\_hostG.sgv\_gcalc\_gfix}, \isn{sgf\_hostG.sgv\_ir\_gfix\_par}, \isn{sri\_tab\_re.sgm\_n2pr\_der}, \isn{sri\_tab\_re.sgm\_gfix\_n2pr\_der}, \isn{sri\_tab\_re.sgm\_der\_pr}, \isn{sri\_tab\_re.sgm\_gfix\_host}, \isn{sri\_tab\_re.sgm\_primrec\_gfix\_iff}, \isn{sri\_tab\_re.sgm\_gfix\_entails\_re}, \isn{sri\_tab.sgm\_pos\_iff}, \isn{sri\_tab.sgm\_neg\_iff}, \isn{sri\_tab\_rev.sgm\_gfix\_sound}, \isn{sri\_tab\_rev.sgm\_gfix\_ati\_not\_admissible}, \isn{sri\_sound.sgm\_halting\_undecided\_re}, \isn{sri\_sound.sgm\_no\_biv\_re}, \isn{sri\_sound.sgm\_ati\_not\_admissible\_re}, \isn{sri\_sound.sgm\_ouniv\_sound}, \isn{sri\_sound.sri\_no\_contra}, \isn{gcalc\_gfix.gi\_embed}.
\par\smallskip\noindent\hangindent=1.5em The proof appendix, Appendix~\ref{app:pf-ctl}: further facts cited in the proofs: \isn{rga.sct\_host\_curry}, \isn{rga.sri\_ord\_num}, \isn{rga.sri\_tab\_numI}, \isn{rga.sca\_Q\_wosr}, \isn{rga.sca\_R1}, \isn{rga.sca\_R2}, \isn{rga.sca\_aux\_host}, \isn{rga.sca\_host\_yablo}, \isn{rga.sgst\_lt01}, \isn{rga.sgsi\_host\_g}, \isn{rga.sgsi\_host\_n}, \isn{rga.sgsi\_rows\_differ}, \isn{rga.sgsi\_rows\_differ\_noX}, \isn{rga.sgsi\_F\_iff\_odd\_noX}, \isn{rga.sgsi\_bot\_iff\_even\_noX}, \isn{rga.sgsi\_odd\_F}, \isn{rga.sgsi\_even\_bot}, \isn{rga.sgsi\_dich\_noX}, \isn{rga.sgsi\_lt\_suc}, \isn{rga.sgsi\_nante\_def}, \isn{rga.sgsi\_ngd}, \isn{rga.sgsi\_nsound}, \isn{rga.sgsi\_nsound\_gfix}, \isn{sri\_host.sca\_R1\_host}, \isn{sri\_host.sca\_R2\_host}, \isn{sri\_host.sri\_ir\_E}, \isn{sri\_host0.sca\_Ypos}, \isn{sri\_host0.sca\_host\_bot}, \isn{sri\_host0.sgst\_A0}, \isn{sri\_host0.sgst\_E0}, \isn{sri\_host0.sgst\_I1}, \isn{sri\_host0.sgsi\_I\_suc}, \isn{sri\_host0.sgsi\_A\_suc}, \isn{sri\_host0.sgsi\_excl}, \isn{sri\_host0.sgsi\_par\_gen}, \isn{sri\_host0.sgsi\_iff\_gen}, \isn{sri\_host0.sgsi\_from\_F1\_gen}, \isn{sri\_host0.sgsi\_ext\_bot\_gen}, \isn{sri\_host0.sgsi\_F0\_bot\_row}, \isn{sri\_host0.sgsi\_I1\_row}, \isn{sri\_host0.sgsi\_ext\_bot\_noE\_gen}, \isn{sri\_host0.sgsi\_not\_admissible\_gen}, \isn{sgsiB\_0}, \isn{sgsiB\_Suc}.
\par\smallskip\noindent\hangindent=1.5em The proof appendix, Appendix~\ref{app:kit-top}: further facts cited in the proofs: \isn{sgf\_ex.sgf\_acc\_pos}, \isn{sgf\_ex.sgf\_acc\_W\_num}, \isn{sgf\_ex.sgf\_acc\_W\_any}, \isn{sgf\_ex.sgr\_pW\_iff\_acc}, \isn{sgf\_ex.sgr\_pacc\_all}, \isn{sgf\_hostG.sgv\_acc\_intro}, \isn{sgf\_hostG.sgv\_TI}, \isn{sgf\_hostG.sgv\_g\_IH}, \isn{rga.sgfpred\_consistent}, \isn{rga.sgfpred\_W\_true}.
\par\smallskip\noindent\hangindent=1.5em The proof appendix, Appendix~\ref{app:veb}: further facts cited in the proofs: \isn{sgf\_hostG.sgv\_LgenR}, \isn{sgf\_hostG.sgv\_TI\_R}, \isn{gcalc\_gfix.sgv\_WF\_gamma0\_of\_RCacc}, \isn{gcalc\_gfix.sgv\_RCacc\_of\_accbiv}, \isn{gcalc\_gfix.g\_WF\_gamma0\_of\_accbiv}, \isn{gcalc\_gfix.g\_accbiv\_of\_WF\_gamma0}, \isn{gcalc\_gfix.vk\_RCall\_main}, \isn{gi.sgv\_gi\_not\_RCacc}, \isn{gi.gi\_WF\_gamma0\_of\_bivalence}, \isn{gi.gi\_not\_AccBiv}, \isn{gi.gi\_not\_WF\_above\_pw}, \isn{gi.gi\_stage\_sound\_below\_pw}, \isn{sgv\_exG.sgv\_RCall\_main}, \isn{sgv\_exG.sgv\_RC\_of\_acc}, \isn{sgv\_exG.sgv\_accbiv\_R}, \isn{sgv\_exG.sgv\_lgen\_hyp\_holds}, \isn{giv\_calc.giv\_WF\_gamma0}, \isn{giv\_calc.giv\_WF\_gamma0\_price}, \isn{rga.omvS\_all\_inst}, \isn{rga.omvS\_guard\_or}, \isn{rga.acc\_stage\_ge}.
\par\smallskip\noindent\hangindent=1.5em The proof appendix, Appendix~\ref{app:dec}: further facts cited in the proofs: \isn{sdt\_tab.sdt\_I\_tr}, \isn{sdt\_tab.sdt\_E\_tr}, \isn{sdt\_tab.sdt\_tr\_posR}, \isn{sri\_host.sdt\_host\_into}, \isn{sdt\_host.sdt\_embed}, \isn{sdt\_hostR.sdt\_embedR}, \isn{sdt\_hostR.sdt\_embedR\_langW}, \isn{sdt\_hostR.sdt\_hostG}, \isn{rga.sdt\_not\_decidedW\_of\_sep}, \isn{rga.sdq\_T1\_decW}, \isn{rga.sdq\_c3\_decW}, \isn{rga.sdt\_T1R}, \isn{rga.sdt\_c3R}, \isn{rga.sds\_pred\_localize}, \isn{gi.sdt\_dec\_vacc\_AccBiv}, \isn{gcalc\_accbiv.sdq\_acc\_B}, \isn{sds\_host.sds\_into}, \isn{sds\_host.sds\_langW}, \isn{sds\_host.sds\_iga\_incl}, \isn{sds\_host.sds\_entR\_gcalc\_gfix}, \isn{sds\_host.sds\_full\_split}, \isn{sds\_host.sds\_full\_list}, \isn{sds\_host.sds\_valid\_of\_R}, \isn{sds\_host.sds\_localizeW}, \isn{sds\_pex.sds\_pex\_ctl}.
\par\smallskip\noindent\hangindent=1.5em The proof appendix, Appendix~\ref{app:tr-conIGA}: further facts cited in the proofs: \isn{c3\_exG.c3\_fold}, \isn{c3\_exG.c3\_ConIGA\_of\_fold}, \isn{c3\_exG.c3\_snd\_table}, \isn{c3\_exG.c3\_nest}, \isn{c3\_exG.c3\_nd\_root}, \isn{c3\_exG.c3\_root\_step}, \isn{c3\_exG.c3\_nd\_intro}, \isn{c3\_exG.c3\_nd\_use}, \isn{c3\_exG.c3\_nd\_cite}, \isn{c3\_exG.c3\_det}, \isn{c3\_exG.c3\_D\_det}, \isn{c3\_exG.c3\_H\_fwd}, \isn{c3\_exG.c3\_H\_bwd}, \isn{c3\_exG.c3\_hb\_all}, \isn{c3\_exG.c3\_C\_swap}, \isn{c3\_exG.c3\_app\_swap}, \isn{c3\_exG.c3\_nd\_pad}, \isn{c3\_exG.c3\_ct\_I}, \isn{c3\_exG.c3\_snd\_of\_R}, \isn{c3\_exG.c3\_snd\_of\_RP}, \isn{c3\_exG.c3\_tr\_ind}, \isn{c3\_exG.c3\_T\_gen}, \isn{c3\_exG.c3\_GAP\_I}, \isn{c3\_exG.c3\_arm\_clo}, \isn{c3\_exG.c3\_clo\_E}, \isn{c3\_exG.c3\_gfix\_arm}, \isn{c3\_exG.c3\_snd\_gfix}, \isn{c3\_exG.c3\_snd\_allI}, \isn{c3\_exG.c3\_natInd\_stage}, \isn{c3\_exG.c3\_cut\_list}, \isn{c3\_exG.c3\_viaL}, \isn{c3\_exG.c3\_viaG}, \isn{rga.c3\_T}, \isn{rga.c3\_tab}, \isn{rga.c3\_inst\_ConIGA}, \isn{rga.iChkI\_faithful}, \isn{rga.tblShift\_hostLg}, \isn{rga.hostL\_drv}, \isn{rga.fcw\_tblWG\_IGA}, \isn{rga.G\_cut1M\_chk}, \isn{rga.G\_goedelE\_chk}, \isn{rga.chkG\_iChkD\_d3SigmaAt}, \isn{rga.chkG\_iChkD\_proves\_sf}, \isn{sri\_tab\_re.c3x\_hostLg\_faithful}, \isn{sri\_tab\_re.c3x\_hostLg\_fires\_iff}, \isn{sri\_tab\_re.c3x\_hostLg\_LX}, \isn{sri\_tab\_re.c3x\_hostLx\_faithful}, \isn{sri\_tab\_re.hg2\_host\_g2t}, \isn{sri\_tab\_re.hg2\_goedel2\_internal\_host}, \isn{sri\_tab\_re.hg2\_goedel2\_sentence\_host}, \isn{c3x\_ix.c3x\_gfixH\_GX}, \isn{sri\_host.hg2\_filt\_strip}, \isn{sri\_host.hg2\_filt\_le}, \isn{sri\_host.hg2\_filt\_empty}, \isn{sri\_host.hg2\_filt\_prf}, \isn{gcalc.hg2\_filter\_strip}, \isn{g2t.hg2\_syn}, \isn{g2t.hg2\_acc}, \isn{g2t.hg2\_ent\_axioms}, \isn{g2t.hg2\_chk\_cut1M}, \isn{g2t.hg2\_chk\_d3}, \isn{g2t.hg2\_chk\_goedelE}, \isn{g2t.hg2\_chk\_proves\_sf}, \isn{g2t.hg2\_chk\_dec}, \isn{g2\_con.goedel2\_textbook}, \isn{g2\_con.goedel1}, \isn{g2\_acc.goedelGT\_refutes}, \isn{g2\_ent.not\_goedelGT\_not\_con\_ent}, \isn{g2\_ent.goedelGT\_under\_ConT\_textbook}, \isn{g2\_ent.ent\_necT}, \isn{g2\_ent.D3\_entT}, \isn{g2\_ent.D3G\_entT}, \isn{g2\_ent.expl\_entT}, \isn{g2\_syn.goedelST\_eq}, \isn{g2\_syn.goedelT\_diag\_ent}, \isn{g2\_syn.goedelT\_diag\_neg\_ent}, \isn{g2\_syn.iPrcT\_dec}, \isn{g2\_syn.iPrcT\_transfer}, \isn{g2\_syn.iPrcT\_transfer2}, \isn{g2\_syn.ConT\_def}, \isn{gcalc\_sig\_strip.sigma\_contrapos}, \isn{c3x\_fkU\_of\_fk0}.
\par\smallskip\noindent\hangindent=1.5em The proof appendix, Appendix~\ref{app:fam-family}: further facts cited in the proofs: \isn{rga.stw\_fk0}, \isn{rga.stw\_fkU}, \isn{rga.stw\_host}, \isn{rga.stw\_trcC\_top}, \isn{rga.stw\_trcCG\_top}, \isn{rga.stw\_tab\_lv}, \isn{rga.stw\_tab\_re}, \isn{rga.stw\_ConL\_faithful}, \isn{rga.stw\_consistent\_via\_ConL}, \isn{rga.stw\_host\_0\_eq}, \isn{rga.stw\_incl\_tab}, \isn{rga.stu\_incl\_tab}, \isn{rga.stu\_acc\_scan}, \isn{rga.stw\_T\_ok}, \isn{rga.stw\_T\_wftx}, \isn{rga.stw\_dist}, \isn{rga.stw\_S\_k}, \isn{rga.c3x\_AUg\_acc}, \isn{rga.c3x\_AUHg\_acc}, \isn{rga.c3xTr\_Nil}, \isn{c3x\_cnvG.cvg\_motive}, \isn{c3x\_cnvG.cvg\_closure}, \isn{sgf\_host.cvg\_cnvG\_finS}, \isn{sgf\_host.c3x\_pair\_sub}, \isn{c3x\_fkU.c3x\_ConL\_gen}, \isn{c3x\_fkU.c3x\_snd\_hostL}, \isn{c3x\_fkU.c3x\_snd\_hostLI}, \isn{c3x\_fkS.c3x\_snd\_sriI}, \isn{c3x\_fkS.c3x\_snd\_sriE}, \isn{c3x\_pair.c3x\_incl}, \isn{c3x\_trc.c3x\_NA\_spT}, \isn{c3x\_trc.c3x\_riCO\_split}, \isn{c3x\_trcCG.cvg\_riCOsp\_spT}, \isn{c3x\_tr.c3x\_tr\_ind}.
\par\smallskip\noindent\hangindent=1.5em The proof appendix, Appendix~\ref{app:lvl-top}: further facts cited in the proofs: \isn{rga.lvp\_lvl}, \isn{rga.lvn\_incl\_tab}, \isn{rga.lvn\_genuine}, \isn{rga.lvn\_IN}, \isn{rga.lvp\_CO}, \isn{rga.lvn\_step\_cond}, \isn{rga.lvn\_step\_condCO}, \isn{rga.lvw\_skel}, \isn{rga.lvw\_S\_of\_skel}, \isn{rga.lvw\_S\_of\_skel0}, \isn{rga.lvw\_Step}, \isn{rga.lvw\_TIN}, \isn{rga.lvw\_TOUT}, \isn{rga.lvw\_TIN\_lv}, \isn{rga.lvw\_TOUT\_lv}, \isn{rga.lvnOK\_le}, \isn{rga.lvn\_closed}, \isn{rga.lvn\_wft}$^\ast$, \isn{rga.lvn\_hostv}, \isn{rga.lvn\_TO\_num}, \isn{rga.lvbd\_SinB\_0}, \isn{rga.lvbd\_SoutB\_0}, \isn{sri\_tab\_re.lvn\_hostLGB\_fires\_iff}, \isn{sri\_tab\_re.lvn\_goedel2\_hostB}, \isn{sri\_tab\_re.c3x\_hostLG\_iff\_bnd}, \isn{sri\_tab\_re.c3x\_hostLx\_fires\_iff}, \isn{sri\_host.c3x\_entB\_bnd\_mono}, \isn{sri\_host.sri\_derivesB\_sub}, \isn{c3x\_ix.chkSriIB\_correct}, \isn{c3x\_chkD.c3x\_faithfulD}, \isn{sgf\_host.sc\_acc\_num}.
\par\smallskip\noindent\hangindent=1.5em The proof appendix, \S\ref{app:lvl-cnf}: further facts cited in the proofs at the notation order: \isn{lvg.lcx\_Con}, \isn{lvg0.lcx\_cross\_not}, \isn{lvg0.lcx\_incl\_NI}, \isn{lvg0.lvg\_incl\_le}, \isn{lvg.lvg\_step\_cond}, \isn{lvg0.lcx\_IN}, \isn{lvg.lcx\_CO}, \isn{lvg.lcx\_X}, \isn{lvg.lcx\_conj\_in}, \isn{lvg0.lvgOK\_B}, \isn{lvg0.lvg\_OK\_kit}, \isn{lvg.lcl\_Con0g}, \isn{lvg.lcl\_COg}, \isn{lvg0.lvg\_goedel2}, \isn{rga.lnp\_cnf\_dn}, \isn{rga.c3\_antisym}.
\par\smallskip\noindent\hangindent=1.5em The proof appendix, \S\ref{app:lvl-cnf}: further facts and constants cited in the proof of \cref{prop:classmem}: \isn{lvg0.lvp\_RIiOg}, \isn{lvg.tcm\_lvwMg}, \isn{lvg.lvw\_Sing}, \isn{lvg.lvw\_Soutg}, \isn{rga.tc0\_cS\_pt}, \isn{rga.lcd\_fin\_lt\_omR}, \isn{rga.lcd\_om\_lt\_om1R}, \isn{rga.lcd\_consistent0}.
\par\smallskip\noindent\hangindent=1.5em The proof appendix, \S\ref{app:lvl-cnf}: further facts cited in the proofs of \cref{prop:classall} and \cref{prop:classset}: \isn{kS.sgv\_wpI\_allW}, \isn{lvgb.lg\_B\_num}, \isn{kS.ir\_impI\_bool}, \isn{rga.lcd\_lvg}, \isn{rga.lcd\_accLaw}, \isn{rga.lcd\_lvgb}, \isn{rga.lcd\_fin\_lt\_om}, \isn{rga.sri\_cnfP\_def}, \isn{lvg.tc0\_V\_mem\_setg}, \isn{rga.tc0\_tout\_set}, \isn{rga.tc0\_V\_mem\_set}, \isn{lvg0.lvg\_hostK}, \isn{lvg0.lvo\_trcG0g}, \isn{lvg0.lvo\_trc0g}, \isn{lvg0.lvo\_Ttg}, \isn{lvg.lvp\_RIoAg}, \isn{lvg0.tcs\_synR}, \isn{lvg0.tcs\_cS\_eq}, \isn{lvg0.tcs\_cS\_pt}, \isn{c3x\_trG.c3x\_DI}, \isn{c3x\_trcG.tc0\_walk\_out}, \isn{c3x\_tr.tc0\_Set\_intro}, \isn{c3x\_tr.tc0\_Set\_tag}, \isn{sri\_host.sri\_ir\_E}.
\par\smallskip\noindent\hangindent=1.5em The proof appendix, Appendix~\ref{app:ct-top}: further facts cited in the proofs: \isn{rga.sri\_gt\_inst}, \isn{rga.sri\_ext\_entails}, \isn{rga.sri\_ext\_mor}, \isn{rga.sc\_ante\_closed}, \isn{rga.sc\_u\_mor}, \isn{rga.sc\_contains\_univ\_wft}, \isn{rga.sc\_assign\_ext\_wft}, \isn{rga.sc\_assign\_id}, \isn{rga.sc\_mention\_lt}, \isn{rga.scl\_WF\_omega\_tab}, \isn{rga.scq\_WF\_omega}, \isn{rga.sgu\_WF\_bh}, \isn{rga.sc\_good\_iff}, \isn{sri\_mor.sri\_mor\_entails}, \isn{sgq\_lkf.sgq\_acc\_all\_lk}, \isn{scl\_ex.scl\_ex\_sgl\_ex}, \isn{scl\_fin.scl\_fin\_sgl\_fin}.
\par\smallskip\noindent\hangindent=1.5em The proof appendix, Appendix~\ref{app:four-top}: further facts cited in the proofs: \isn{rga.acc\_stage\_ge\_gen}, \isn{rga.sgs\_rel\_bOpC}, \isn{rga.sgs\_rel\_oOpC}, \isn{rga.sgs\_rel\_oOpCK}, \isn{rga.sgsq\_accRelN\_pk}, \isn{rga.sgq\_k\_inst}, \isn{rga.sgq\_tab}, \isn{sgs\_emb}, \isn{sgb\_ex.sgb\_m\_all}, \isn{sgb\_ex.sgb\_TI}, \isn{sgb\_ex.sgb\_IH}, \isn{sgf\_host0.sgo\_cTI}, \isn{sgf\_host0.sgo\_cIH}, \isn{sgl\_k.sgl\_WTI}, \isn{sgl\_k.sgl\_WIH}, \isn{sgf\_host.sgcw\_WF\_T}.
\par\smallskip\noindent\hangindent=1.5em The proof appendix, Appendix~\ref{app:cmp-top}: further facts cited in the proofs: \isn{sgf\_host.sgc\_via}, \isn{sgf\_host.sgc\_GTI\_of\_WF\_R}, \isn{sgf\_host.sgc\_B87\_lit\_T}, \isn{sgf\_host.sgc\_B87\_uni\_T}, \isn{rga.gz\_prog\_stepR}, \isn{rga.gzA\_con\_of\_GTI\_hyp}, \isn{rga.sgc\_lit\_of\_T}, \isn{rga.sgv\_omv\_trmWF\_natD\_wf}, \isn{rga.oOp\_bh\_bridge}, \isn{rga.accRelO\_bOpC}, \isn{rga.accRelO\_oOp}, \isn{rga.accRelN\_oOp\_eq}, \isn{sgf\_hostv.sgq\_wf\_of\_acc\_all}, \isn{sri\_sound.sri\_base\_omega\_true}.
\par\smallskip\noindent\hangindent=1.5em The proof appendix, \S\ref{app:cmp-bound}: further facts and constants cited with the bound theorems: \isn{otw\_emb}$^\circ$, \isn{b87\_fs}$^\circ$, \isn{b87w\_fs}$^\circ$, \isn{b87c\_H}$^\circ$, \isn{b87cw\_H}$^\circ$, \isn{otw\_cnk}$^\circ$, \isn{b87c\_c}$^\circ$, \isn{b87c\_step}, \isn{ot\_wf\_cnt}, \isn{otq\_wf\_cnt}, \isn{b87c\_H\_unf}, \isn{b87c\_H\_core}, \isn{b87c\_lem36a}, \isn{b87cw\_lem36a}, \isn{b87c\_H\_num}, \isn{b87c\_test\_D01}, \isn{b87c\_c\_cnk}, \isn{b87cw\_c\_seq}, \isn{rga.pr2fi\_oSeq}, \isn{rga.sgcw\_reading}, \isn{rga.pr2fi\_oSeqU\_eq}, \isn{rga.b87c\_no\_witness}, \isn{rga.b87c\_lt\_read}, \isn{b87\_two}, \isn{rga.b87c\_nodesc\_iff\_rel}, \isn{b87c\_emb\_fs}, \isn{b87c\_emb\_H}, \isn{b87w\_embw}$^\circ$, \isn{b87w\_embw\_lt}, \isn{b87w\_embq\_rho}, \isn{rga.pr2fi\_oEmbQ\_code}, \isn{rga.sgcw\_od\_pjp}, \isn{b87w\_seq\_valid}, \isn{rga.b87cw\_bound\_desc\_tight}, \isn{rga.b87cw\_desc\_live}.
\par\smallskip\noindent\hangindent=1.5em The proof appendix, \S\ref{app:cmp-idv}: further facts and constants of section~4 of Buchholz 1987 at every finite level: \isn{idv\_op}$^\circ$, \isn{idv\_fm}$^\circ$, \isn{idv\_len}$^\circ$, \isn{idv\_rN}$^\circ$, \isn{idv\_pos}$^\circ$, \isn{idv\_LNp}$^\circ$, \isn{idv\_opinst}$^\circ$, \isn{idv\_remark}, \isn{idv\_true}$^\circ$, \isn{idv\_Dp}$^\circ$, \isn{idv\_Lo}$^\circ$, \isn{idv\_D}$^\circ$, \isn{idv\_D\_unf}, \isn{idv\_cstage}, \isn{idv\_ll\_T}, \isn{idv\_bas}$^\circ$, \isn{idv\_kG}$^\circ$, \isn{idv\_l41a}, \isn{idv\_l41b}, \isn{idv\_l42a}, \isn{idv\_l42b}, \isn{idv\_l42c}, \isn{idv\_inv}, \isn{idv\_l43\_and1}, \isn{idv\_l43\_and2}, \isn{idv\_l43\_all}, \isn{idv\_l43\_Pl}, \isn{idv\_l43\_NPl}, \isn{idv\_inv\_or}, \isn{idv\_l44}, \isn{idv\_l45}, \isn{idv\_l45\_it}, \isn{idv\_l46}, \isn{idv\_prl\_step}, \isn{idv\_l46\_ctrl}, \isn{idv\_l47}, \isn{idv\_l48}, \isn{idv\_l47\_gen}, \isn{idv\_kb}$^\circ$, \isn{idv\_arr}$^\circ$, \isn{idv\_l49a}, \isn{idv\_l49b}, \isn{idv\_l410}, \isn{idv\_l411}, \isn{idv\_l410\_Pl}, \isn{idv\_l412}, \isn{idv\_l412\_prop}, \isn{idv\_l412\_gen}, \isn{idv\_G\_inst}, \isn{idv\_kG\_star}, \isn{idv\_l413}, \isn{idv\_l413\_ctrl}, \isn{idv\_ax\_sent}, \isn{idv\_ax\_LID}, \isn{idv\_prv\_ax}, \isn{idv\_prv\_cuts}, \isn{idv\_prv\_mp}, \isn{idv\_prop2}, \isn{idv\_prop2\_sent}, \isn{idv\_rm0}, \isn{idv\_prop1}, \isn{idv\_allc\_kb}, \isn{idv\_ax\_qfR}, \isn{idv\_ax\_ind}, \isn{idv\_ax\_p1}, \isn{idv\_ax\_p2}, \isn{idv\_pl\_inst}, \isn{idv\_eq\_kb}, \isn{idv\_l414}, \isn{idv\_l414\_1}, \isn{idv\_cuts}, \isn{idv\_B87S}$^\circ$, \isn{idv\_RB87}$^\circ$, \isn{idv\_B87T}$^\circ$, \isn{idv\_Tsh}$^\circ$, \isn{idv\_ax\_pair\_Q}, \isn{idu\_B87SU}$^\circ$, \isn{idu\_B87TU}$^\circ$, \isn{idv\_prv\_Tot\_wit}, \isn{idv\_prv\_Tot\_sub}, \isn{idv\_prv\_Tot\_rec}, \isn{idv\_TI}$^\circ$, \isn{idv\_F0}$^\circ$, \isn{idv\_ND}$^\circ$, \isn{idv\_W\_pl1}, \isn{idv\_Q}$^\circ$, \isn{idv\_AE\_mono}, \isn{idu\_TI\_B87}, \isn{idv\_thm40\_ctrl}.
\par\smallskip\noindent\hangindent=1.5em The proof appendix, \S\ref{app:cmp-idw}: further facts of section~4 of Buchholz 1987 at level~$\omega$: \isn{idw\_prv\_of\_ax}, \isn{idw\_prv\_of\_idv}, \isn{idw\_ax\_new\_ctrl}, \isn{idw\_cstage}, \isn{idw\_l45}, \isn{idw\_l46}, \isn{idw\_l47}, \isn{idw\_l48\_omega}, \isn{idw\_prop1w}, \isn{idw\_inst\_P2T}, \isn{idw\_l414}, \isn{idw\_H\_dom}, \isn{idw\_F4\_bound}, \isn{idw\_DescW\_def}, \isn{idw\_Tsh\_bound}, \isn{idw\_ax\_Q}, \isn{idw\_TI\_q\_sent}, \isn{idw\_TI\_false}, \isn{idw\_TI\_ctrl}, \isn{idw\_NDS\_ctrl}.
\par\smallskip\noindent\hangindent=1.5em The proof appendix, \S\ref{app:cmp-id1}: further facts and constants of section~4 of Buchholz 1987 at level~1, with the facts of its section~3 and of the syntax that it uses: \isn{id1\_tm}$^\circ$, \isn{id1\_op}$^\circ$, \isn{id1\_fm}$^\circ$, \isn{id1\_neg}$^\circ$, \isn{id1\_opwf}$^\circ$, \isn{id1\_len}$^\circ$, \isn{id1\_rN}$^\circ$, \isn{id1\_pos0}$^\circ$, \isn{id1\_LNp}$^\circ$, \isn{id1\_sent}$^\circ$, \isn{id1\_true}$^\circ$, \isn{id1\_sig1}$^\circ$, \isn{id1\_star}$^\circ$, \isn{id1\_tcl}$^\circ$, \isn{id1\_RB87}$^\circ$, \isn{id1\_B87S}$^\circ$, \isn{id1\_B87T}$^\circ$, \isn{id1i\_D0}$^\circ$, \isn{id1i\_D}$^\circ$, \isn{id1i\_bas}$^\circ$, \isn{id1i\_kG}$^\circ$, \isn{id1i\_kb}$^\circ$, \isn{id1i\_arr}$^\circ$, \isn{id1g\_ll}$^\circ$, \isn{id1g\_add}$^\circ$, \isn{id1s\_le}$^\circ$, \isn{ot\_T}$^\circ$, \isn{b87c\_D}$^\circ$, \isn{id1s\_l31a}, \isn{id1s\_l38b}, \isn{id1i\_cstage}, \isn{id1i\_l41a}, \isn{id1i\_l41b}, \isn{id1i\_l42a}, \isn{id1i\_l42b}, \isn{id1i\_l42c}, \isn{id1i\_inv}, \isn{id1i\_l43\_and1}, \isn{id1i\_l43\_and2}, \isn{id1i\_l43\_all}, \isn{id1i\_l44}, \isn{id1i\_l45}, \isn{id1i\_l45\_it}, \isn{id1i\_l46}, \isn{id1i\_l47}, \isn{id1i\_l47\_gen}, \isn{id1i\_l48}, \isn{id1i\_l49a}, \isn{id1i\_l49b}, \isn{id1i\_l410}, \isn{id1i\_l411}, \isn{id1i\_l411\_1}, \isn{id1i\_l412}, \isn{id1i\_l412\_gen}, \isn{id1i\_l413}, \isn{id1i\_Om\_dom}, \isn{id1i\_Om\_fs}, \isn{id1i\_prop1}, \isn{id1i\_ax\_qfR}, \isn{id1i\_ax\_ind}, \isn{id1i\_ax\_p1}, \isn{id1i\_ax\_p2}, \isn{id1i\_ax\_leib}, \isn{id1i\_prop2}, \isn{id1i\_prop2\_0}, \isn{id1i\_l414}, \isn{id1i\_l414\_1}, \isn{id1i\_cuts}, \isn{id1\_B87\_shift\_pl1}, \isn{id1\_ax\_Refl}, \isn{id1\_prv\_mp}, \isn{id1i\_arr9}, \isn{id1\_star\_N}, \isn{id1\_star\_N\_cex}, \isn{id1\_rN\_star}, \isn{id1i\_numN\_kb}, \isn{id1i\_numN\_v}.
\par\smallskip\noindent\hangindent=1.5em \S\ref{sec:interp}: the interpretation of the accessibility calculus (\cref{thm:interp}, \cref{cor:interp}), with the mechanized pairs of the chain of \S\ref{sec:cmp-other}: \isn{rga.sit\_interp}, \isn{rga.sit\_interp\_dar}, \isn{rga.sit\_consistent}, \isn{gi.gi\_acc\_iff\_below\_pw}, \isn{rga.cv5\_specp\_ok}, \isn{rga.cv5p\_W1}, \isn{rga.cv5p\_W2\_x}, \isn{rga.cv5p\_W\_inv}, \isn{rga.cv5\_interp\_AE}, \isn{rga.cv5\_interp\_dar}, \isn{rga.cv5\_consistent}, \isn{rga.cv5\_Sd\_read}, \isn{rga.cv5\_Kd\_read}, \isn{rga.cv5\_Ld\_read}, \isn{rga.sit\_ind\_ax}, \isn{rga.sit\_rgd\_iff}, \isn{sit\_derives}$^\circ$, \isn{sit\_spec\_ok}$^\circ$, \isn{sit\_derives\_sub}, \isn{sit\_ind\_axiom}, \isn{sit\_fp\_inv}, \isn{sit\_prS\_all}, \isn{rga.sit\_prS\_host}, \isn{sit\_S2\_ok}, \isn{rga.sit\_S2\_ind\_host}, \isn{rga.sit\_S2\_clo\_host}, \isn{rga.sit\_S2\_inv\_host}, \isn{rga.sgu\_consistent}.
\par\smallskip\noindent\hangindent=1.5em The proof appendix, \S\ref{app:cmp-interp}: further facts and constants of the interpretation: \isn{sit\_tm}$^\circ$, \isn{sit\_fm}$^\circ$, \isn{sit\_wf}$^\circ$, \isn{sit\_CloAx}$^\circ$, \isn{sit\_IndAx}$^\circ$, \isn{sit\_weakG}, \isn{sit\_weakD}, \isn{sit\_rename}, \isn{sit\_subst1}, \isn{sit\_cut}, \isn{sit\_eq\_sym}, \isn{sit\_eq\_trans}, \isn{sit\_eq\_congS}, \isn{sit\_eq\_congC}, \isn{sit\_eq\_cong\_tm}, \isn{sit\_eq\_replB}, \isn{sit\_derives\_ok}, \isn{rga.sit\_trt}$^\circ$, \isn{rga.sit\_tr}$^\circ$, \isn{rga.sig\_kc}$^\circ$, \isn{rga.sit\_W}$^\circ$, \isn{rga.sit\_Phi}$^\circ$, \isn{rga.sit\_W\_eq}, \isn{rga.sit\_W\_ok}, \isn{rga.sit\_Phi\_pos}, \isn{rga.sit\_unfold}, \isn{rga.sit\_body\_id}, \isn{rga.sit\_tr\_subst}, \isn{rga.sit\_tr\_s0}, \isn{rga.sit\_tr\_sg}, \isn{rga.sit\_clo\_ax}, \isn{rga.sit\_clo\_rule}, \isn{rga.sit\_ind\_rule}, \isn{rga.sit\_step}, \isn{sgf\_host.sgf\_ir\_gfix}, \isn{rga.sit\_interp\_gen}, \isn{rga.sit\_tr\_impI}, \isn{rga.sit\_tr\_impE}, \isn{rga.sit\_ax\_eqs}, \isn{rga.sit\_ax\_suc}, \isn{rga.sit\_rgd\_B}, \isn{rga.sit\_dq}$^\circ$, \isn{rga.sit\_rgd}$^\circ$, \isn{rga.sit\_dar}$^\circ$, \isn{rga.sit\_dar\_rgd}, \isn{rga.sit\_interp\_ar}, \isn{sit\_zero\_or\_suc}, \isn{rga.sit\_ZS\_host}, \isn{sit\_prS}$^\circ$, \isn{sit\_S2}$^\circ$.
\par}

\subsection*{Alphabetical index of names}
Each name is followed by the page of this appendix where its statement is printed, and
by the statements of the paper that it backs.

{\footnotesize\raggedright\begin{multicols}{2}
\par\noindent\hangindent=1em \isn{rga.acc\_stage\_ge}, p.~\pageref{st:acc-stage-ge}; App.~\ref{app:veb}
\par\noindent\hangindent=1em \isn{rga.acc\_stage\_ge\_gen}, p.~\pageref{st:acc-stage-ge-gen}; App.~\ref{app:four-top}
\par\noindent\hangindent=1em \isn{rga.accRelN\_oOp\_eq}, p.~\pageref{st:accRelN-oOp-eq}; App.~\ref{app:cmp-top}
\par\noindent\hangindent=1em \isn{rga.accRelO\_bOpC}, p.~\pageref{st:accRelO-bOpC}; App.~\ref{app:cmp-top}
\par\noindent\hangindent=1em \isn{rga.accRelO\_oOp}, p.~\pageref{st:accRelO-oOp}; App.~\ref{app:cmp-top}
\par\noindent\hangindent=1em \isn{ante\_acc}, locale, assumption or constant; \ref{def:table}
\par\noindent\hangindent=1em \isn{ante\_gd}, locale, assumption or constant; \ref{def:table}
\par\noindent\hangindent=1em \isn{b87\_fs}, locale, assumption or constant; \S\ref{app:cmp-bound}
\par\noindent\hangindent=1em \isn{b87\_terminates}, p.~\pageref{st:b87-terminates}; \S\ref{sec:cmp-limits}
\par\noindent\hangindent=1em \isn{b87\_two}, p.~\pageref{st:b87-two}; \S\ref{app:cmp-bound}
\par\noindent\hangindent=1em \isn{rga.b87c\_bound}, p.~\pageref{st:b87c-bound}; \S\ref{sec:cmp-term}
\par\noindent\hangindent=1em \isn{rga.b87c\_bound\_desc}, p.~\pageref{st:b87c-bound-desc}; \S\ref{sec:cmp-wfk}
\par\noindent\hangindent=1em \isn{rga.b87c\_bound\_descU}, p.~\pageref{st:b87c-bound-descU}; \S\ref{sec:cmp-wfw}
\par\noindent\hangindent=1em \isn{rga.b87c\_bound\_uni}, p.~\pageref{st:b87c-bound-uni}; \S\ref{sec:cmp-term}
\par\noindent\hangindent=1em \isn{rga.b87c\_boundW}, p.~\pageref{st:b87c-boundW}; \S\ref{sec:cmp-term}
\par\noindent\hangindent=1em \isn{b87c\_c}, locale, assumption or constant; \S\ref{app:cmp-bound}
\par\noindent\hangindent=1em \isn{b87c\_c\_cnk}, p.~\pageref{st:b87c-c-cnk}; \S\ref{app:cmp-bound}
\par\noindent\hangindent=1em \isn{b87c\_D}, locale, assumption or constant; \S\ref{app:cmp-id1}
\par\noindent\hangindent=1em \isn{b87c\_emb\_fs}, p.~\pageref{st:b87c-emb-fs}; \S\ref{app:cmp-bound}
\par\noindent\hangindent=1em \isn{b87c\_emb\_H}, p.~\pageref{st:b87c-emb-H}; \S\ref{app:cmp-bound}
\par\noindent\hangindent=1em \isn{b87c\_H}, locale, assumption or constant; \S\ref{app:cmp-bound}
\par\noindent\hangindent=1em \isn{b87c\_H\_core}, p.~\pageref{st:b87c-H-core}; \S\ref{app:cmp-bound}
\par\noindent\hangindent=1em \isn{b87c\_H\_num}, p.~\pageref{st:b87c-H-num}; \S\ref{app:cmp-bound}
\par\noindent\hangindent=1em \isn{b87c\_H\_unf}, p.~\pageref{st:b87c-H-unf}; \S\ref{app:cmp-bound}
\par\noindent\hangindent=1em \isn{b87c\_lem36a}, p.~\pageref{st:b87c-lem36a}; \S\ref{app:cmp-bound}
\par\noindent\hangindent=1em \isn{rga.b87c\_lt\_read}, p.~\pageref{st:b87c-lt-read}; \S\ref{app:cmp-bound}
\par\noindent\hangindent=1em \isn{rga.b87c\_matrix}, p.~\pageref{st:b87c-matrix}; \S\ref{sec:cmp-term}
\par\noindent\hangindent=1em \isn{rga.b87c\_no\_witness}, p.~\pageref{st:b87c-no-witness}; \S\ref{app:cmp-bound}
\par\noindent\hangindent=1em \isn{rga.b87c\_nodesc\_iff}, p.~\pageref{st:b87c-nodesc-iff}; \S\ref{sec:cmp-wfk}
\par\noindent\hangindent=1em \isn{rga.b87c\_nodesc\_iff\_rel}, p.~\pageref{st:b87c-nodesc-iff-rel}; \S\ref{app:cmp-bound}
\par\noindent\hangindent=1em \isn{rga.b87c\_nodescU\_iff}, p.~\pageref{st:b87c-nodescU-iff}; \S\ref{sec:cmp-wfw}
\par\noindent\hangindent=1em \isn{rga.b87c\_not\_thm40}, p.~\pageref{st:b87c-not-thm40}; \S\ref{sec:cmp-term}
\par\noindent\hangindent=1em \isn{rga.b87c\_not\_thm40\_uni}, p.~\pageref{st:b87c-not-thm40-uni}; \S\ref{sec:cmp-term}
\par\noindent\hangindent=1em \isn{rga.b87c\_not\_thm40W}, p.~\pageref{st:b87c-not-thm40W}; \S\ref{sec:cmp-term}, \S\ref{sec:cmp-wfq}
\par\noindent\hangindent=1em \isn{b87c\_step}, p.~\pageref{st:b87c-step}; \S\ref{app:cmp-bound}
\par\noindent\hangindent=1em \isn{b87c\_test\_D01}, p.~\pageref{st:b87c-test-D01}; \S\ref{app:cmp-bound}
\par\noindent\hangindent=1em \isn{rga.b87cw\_bound\_desc}, p.~\pageref{st:b87cw-bound-desc}; \S\ref{sec:cmp-wfq}
\par\noindent\hangindent=1em \isn{rga.b87cw\_bound\_desc\_tight}, p.~\pageref{st:b87cw-bound-desc-tight}; \S\ref{app:cmp-bound}
\par\noindent\hangindent=1em \isn{b87cw\_c\_seq}, p.~\pageref{st:b87cw-c-seq}; \S\ref{app:cmp-bound}
\par\noindent\hangindent=1em \isn{rga.b87cw\_desc\_live}, p.~\pageref{st:b87cw-desc-live}; \S\ref{app:cmp-bound}
\par\noindent\hangindent=1em \isn{b87cw\_H}, locale, assumption or constant; \S\ref{app:cmp-bound}
\par\noindent\hangindent=1em \isn{b87cw\_lem36a}, p.~\pageref{st:b87cw-lem36a}; \S\ref{app:cmp-bound}
\par\noindent\hangindent=1em \isn{rga.b87cw\_lt\_read}, p.~\pageref{st:b87cw-lt-read}; \S\ref{sec:cmp-wfq}
\par\noindent\hangindent=1em \isn{rga.b87cw\_matrix}, p.~\pageref{st:b87cw-matrix}; \S\ref{sec:cmp-term}, \S\ref{sec:cmp-wfq}
\par\noindent\hangindent=1em \isn{rga.b87cw\_nodesc\_iff}, p.~\pageref{st:b87cw-nodesc-iff}; \S\ref{sec:cmp-wfq}
\par\noindent\hangindent=1em \isn{b87w\_embq\_rho}, p.~\pageref{st:b87w-embq-rho}; \S\ref{app:cmp-bound}
\par\noindent\hangindent=1em \isn{b87w\_embw}, locale, assumption or constant; \S\ref{app:cmp-bound}
\par\noindent\hangindent=1em \isn{b87w\_embw\_lt}, p.~\pageref{st:b87w-embw-lt}; \S\ref{sec:cmp-wfq}, \S\ref{app:cmp-bound}
\par\noindent\hangindent=1em \isn{b87w\_fs}, locale, assumption or constant; \S\ref{app:cmp-bound}
\par\noindent\hangindent=1em \isn{b87w\_seq\_valid}, p.~\pageref{st:b87w-seq-valid}; \S\ref{app:cmp-bound}
\par\noindent\hangindent=1em \isn{b87w\_terminates}, p.~\pageref{st:b87w-terminates}; \S\ref{sec:cmp-limits}
\par\noindent\hangindent=1em \isn{b87w\_valid\_terminates}, p.~\pageref{st:b87w-valid-terminates}; App.~\ref{app:hydra}
\par\noindent\hangindent=1em \isn{bwe\_c\_def}, p.~\pageref{st:bwe-c-def}; \S\ref{sec:cmp-wfq}
\par\noindent\hangindent=1em \isn{rga.bwe\_code\_emb}, p.~\pageref{st:bwe-code-emb}; \S\ref{sec:cmp-wfq}
\par\noindent\hangindent=1em \isn{bwe\_down}, p.~\pageref{st:bwe-down}; \S\ref{sec:cmp-wfq}
\par\noindent\hangindent=1em \isn{bwe\_emb}, p.~\pageref{st:bwe-emb}; \S\ref{sec:cmp-wfq}
\par\noindent\hangindent=1em \isn{rga.bwe\_fld\_iso}, p.~\pageref{st:bwe-fld-iso}; \S\ref{sec:cmp-wfq}
\par\noindent\hangindent=1em \isn{rga.bwe\_fld\_rd}, p.~\pageref{st:bwe-fld-rd}; \S\ref{sec:cmp-wfq}
\par\noindent\hangindent=1em \isn{rga.bwe\_not\_below0}, p.~\pageref{st:bwe-not-below0}; \S\ref{sec:cmp-wfq}
\par\noindent\hangindent=1em \isn{rga.bwe\_out}, p.~\pageref{st:bwe-out}; \S\ref{sec:cmp-wfq}
\par\noindent\hangindent=1em \isn{bwe\_top0\_seg}, p.~\pageref{st:bwe-top0-seg}; \S\ref{sec:cmp-wfq}
\par\noindent\hangindent=1em \isn{rga.bzw\_instance}, p.~\pageref{st:bzw-instance}; App.~\ref{app:hydra}
\par\noindent\hangindent=1em \isn{rga.bzw\_lit\_of\_uniG}, p.~\pageref{st:bzw-lit-of-uniG}; App.~\ref{app:hydra}
\par\noindent\hangindent=1em \isn{rga.bzw\_unguarded}, p.~\pageref{st:bzw-unguarded}; App.~\ref{app:hydra}
\par\noindent\hangindent=1em \isn{rga.bzw\_uniG}, p.~\pageref{st:bzw-uniG}; App.~\ref{app:hydra}
\par\noindent\hangindent=1em \isn{rga.bzw\_uniG\_reading}, p.~\pageref{st:bzw-uniG-reading}; App.~\ref{app:hydra}
\par\noindent\hangindent=1em \isn{rga.bzw\_uniG\_reading\_dec}, p.~\pageref{st:bzw-uniG-reading-dec}; App.~\ref{app:hydra}
\par\noindent\hangindent=1em \isn{rga.bzw\_uniG\_reading\_tree}, p.~\pageref{st:bzw-uniG-reading-tree}; App.~\ref{app:hydra}
\par\noindent\hangindent=1em \isn{rga.bzw\_uniG\_sc}, p.~\pageref{st:bzw-uniG-sc}; App.~\ref{app:hydra}
\par\noindent\hangindent=1em \isn{bzw\_valid\_terminates}, p.~\pageref{st:bzw-valid-terminates}; App.~\ref{app:hydra}
\par\noindent\hangindent=1em \isn{rga.bzwUniG\_def}, p.~\pageref{st:bzwUniG-def}; App.~\ref{app:hydra}
\par\noindent\hangindent=1em \isn{rga.c3\_ante\_def}, p.~\pageref{st:c3-ante-def}; \ref{thm:conIGA}
\par\noindent\hangindent=1em \isn{rga.c3\_antisym}, p.~\pageref{st:c3-antisym}; \S\ref{app:lvl-cnf}
\par\noindent\hangindent=1em \isn{c3\_exG.c3\_app\_swap}, p.~\pageref{st:c3-app-swap}; App.~\ref{app:tr-conIGA}
\par\noindent\hangindent=1em \isn{rga.c3\_ar\_def}, p.~\pageref{st:c3-ar-def}; \ref{thm:conIGA}
\par\noindent\hangindent=1em \isn{c3\_exG.c3\_arm\_clo}, p.~\pageref{st:c3-arm-clo}; App.~\ref{app:tr-conIGA}
\par\noindent\hangindent=1em \isn{c3\_exG.c3\_C\_swap}, p.~\pageref{st:c3-C-swap}; App.~\ref{app:tr-conIGA}
\par\noindent\hangindent=1em \isn{c3\_exG.c3\_clo\_E}, p.~\pageref{st:c3-clo-E}; App.~\ref{app:tr-conIGA}
\par\noindent\hangindent=1em \isn{c3\_ex.c3\_ConIGA}, p.~\pageref{st:c3-ConIGA}; \ref{thm:conIGA}
\par\noindent\hangindent=1em \isn{c3\_exG.c3\_ConIGA\_of\_fold}, p.~\pageref{st:c3-ConIGA-of-fold}; App.~\ref{app:tr-conIGA}
\par\noindent\hangindent=1em \isn{rga.c3\_ConIGA\_of\_Rfn}, p.~\pageref{st:c3-ConIGA-of-Rfn}; \ref{prop:rfn}
\par\noindent\hangindent=1em \isn{rga.c3\_consistent}, p.~\pageref{st:c3-consistent}; \ref{thm:conIGA}
\par\noindent\hangindent=1em \isn{c3\_exG.c3\_ct\_I}, p.~\pageref{st:c3-ct-I}; App.~\ref{app:tr-conIGA}
\par\noindent\hangindent=1em \isn{c3\_exG.c3\_cut\_list}, p.~\pageref{st:c3-cut-list}; App.~\ref{app:tr-conIGA}
\par\noindent\hangindent=1em \isn{c3\_exG.c3\_D\_det}, p.~\pageref{st:c3-D-det}; App.~\ref{app:tr-conIGA}
\par\noindent\hangindent=1em \isn{c3\_exG.c3\_det}, p.~\pageref{st:c3-det}; App.~\ref{app:tr-conIGA}
\par\noindent\hangindent=1em \isn{c3\_exG.c3\_fold}, p.~\pageref{st:c3-fold}; App.~\ref{app:tr-conIGA}
\par\noindent\hangindent=1em \isn{c3\_exG.c3\_GAP\_I}, p.~\pageref{st:c3-GAP-I}; App.~\ref{app:tr-conIGA}
\par\noindent\hangindent=1em \isn{c3\_exG.c3\_gfix\_arm}, p.~\pageref{st:c3-gfix-arm}; App.~\ref{app:tr-conIGA}
\par\noindent\hangindent=1em \isn{c3\_exG.c3\_H\_bwd}, p.~\pageref{st:c3-H-bwd}; App.~\ref{app:tr-conIGA}
\par\noindent\hangindent=1em \isn{c3\_exG.c3\_H\_fwd}, p.~\pageref{st:c3-H-fwd}; App.~\ref{app:tr-conIGA}
\par\noindent\hangindent=1em \isn{c3\_exG.c3\_hb\_all}, p.~\pageref{st:c3-hb-all}; App.~\ref{app:tr-conIGA}
\par\noindent\hangindent=1em \isn{rga.c3\_IGA\_consistent\_via\_ConIGA}, p.~\pageref{st:c3-IGA-consistent-via-ConIGA}; \ref{thm:conIGA}
\par\noindent\hangindent=1em \isn{rga.c3\_inst\_ConIGA}, p.~\pageref{st:c3-inst-ConIGA}; App.~\ref{app:tr-conIGA}
\par\noindent\hangindent=1em \isn{c3\_exG.c3\_natInd\_stage}, p.~\pageref{st:c3-natInd-stage}; App.~\ref{app:tr-conIGA}
\par\noindent\hangindent=1em \isn{c3\_exG.c3\_nd\_cite}, p.~\pageref{st:c3-nd-cite}; App.~\ref{app:tr-conIGA}
\par\noindent\hangindent=1em \isn{c3\_exG.c3\_nd\_intro}, p.~\pageref{st:c3-nd-intro}; App.~\ref{app:tr-conIGA}
\par\noindent\hangindent=1em \isn{c3\_exG.c3\_nd\_pad}, p.~\pageref{st:c3-nd-pad}; App.~\ref{app:tr-conIGA}
\par\noindent\hangindent=1em \isn{c3\_exG.c3\_nd\_root}, p.~\pageref{st:c3-nd-root}; App.~\ref{app:tr-conIGA}
\par\noindent\hangindent=1em \isn{c3\_exG.c3\_nd\_use}, p.~\pageref{st:c3-nd-use}; App.~\ref{app:tr-conIGA}
\par\noindent\hangindent=1em \isn{c3\_exG.c3\_nest}, p.~\pageref{st:c3-nest}; App.~\ref{app:tr-conIGA}
\par\noindent\hangindent=1em \isn{c3\_exG.c3\_Rfn}, p.~\pageref{st:c3-Rfn}; \ref{prop:rfn}
\par\noindent\hangindent=1em \isn{rga.c3\_Rfn\_not\_iga}, p.~\pageref{st:c3-Rfn-not-iga}; \ref{prop:rfn}
\par\noindent\hangindent=1em \isn{rga.c3\_Rfn\_sep}, p.~\pageref{st:c3-Rfn-sep}; \ref{prop:rfn}
\par\noindent\hangindent=1em \isn{rga.c3\_root\_preG}, p.~\pageref{st:c3-root-preG}; \ref{prop:rfn}
\par\noindent\hangindent=1em \isn{c3\_exG.c3\_root\_step}, p.~\pageref{st:c3-root-step}; App.~\ref{app:tr-conIGA}
\par\noindent\hangindent=1em \isn{rga.c3\_separation}, p.~\pageref{st:c3-separation}; \ref{thm:conIGA}
\par\noindent\hangindent=1em \isn{c3\_exG.c3\_snd\_allI}, p.~\pageref{st:c3-snd-allI}; App.~\ref{app:tr-conIGA}
\par\noindent\hangindent=1em \isn{c3\_exG.c3\_snd\_gfix}, p.~\pageref{st:c3-snd-gfix}; App.~\ref{app:tr-conIGA}
\par\noindent\hangindent=1em \isn{c3\_exG.c3\_snd\_of\_R}, p.~\pageref{st:c3-snd-of-R}; App.~\ref{app:tr-conIGA}
\par\noindent\hangindent=1em \isn{c3\_exG.c3\_snd\_of\_RP}, p.~\pageref{st:c3-snd-of-RP}; App.~\ref{app:tr-conIGA}
\par\noindent\hangindent=1em \isn{c3\_exG.c3\_snd\_table}, p.~\pageref{st:c3-snd-table}; App.~\ref{app:tr-conIGA}
\par\noindent\hangindent=1em \isn{rga.c3\_sound}, p.~\pageref{st:c3-sound}; \ref{thm:conIGA}
\par\noindent\hangindent=1em \isn{rga.c3\_T}, p.~\pageref{st:c3-T}; App.~\ref{app:tr-conIGA}
\par\noindent\hangindent=1em \isn{rga.c3\_T\_ConIGA}, p.~\pageref{st:c3-T-ConIGA}; \ref{thm:conIGA}, \S\ref{sec:cmp-con}
\par\noindent\hangindent=1em \isn{c3\_exG.c3\_T\_gen}, p.~\pageref{st:c3-T-gen}; App.~\ref{app:tr-conIGA}
\par\noindent\hangindent=1em \isn{rga.c3\_T\_Rfn}, p.~\pageref{st:c3-T-Rfn}; \ref{prop:rfn}
\par\noindent\hangindent=1em \isn{rga.c3\_tab}, p.~\pageref{st:c3-tab}; App.~\ref{app:tr-conIGA}
\par\noindent\hangindent=1em \isn{c3\_exG.c3\_tr\_ind}, p.~\pageref{st:c3-tr-ind}; App.~\ref{app:tr-conIGA}
\par\noindent\hangindent=1em \isn{c3\_exG.c3\_viaG}, p.~\pageref{st:c3-viaG}; App.~\ref{app:tr-conIGA}
\par\noindent\hangindent=1em \isn{c3\_exG.c3\_viaL}, p.~\pageref{st:c3-viaL}; App.~\ref{app:tr-conIGA}
\par\noindent\hangindent=1em \isn{rga.c3Rfn\_def}, p.~\pageref{st:c3Rfn-def}; \ref{prop:rfn}
\par\noindent\hangindent=1em \isn{rga.c3RfnI\_def}, p.~\pageref{st:c3RfnI-def}; \ref{prop:rfn}
\par\noindent\hangindent=1em \isn{rga.c3x\_AUg\_acc}, p.~\pageref{st:c3x-AUg-acc}; App.~\ref{app:fam-family}
\par\noindent\hangindent=1em \isn{rga.c3x\_AUHg\_acc}, p.~\pageref{st:c3x-AUHg-acc}; App.~\ref{app:fam-family}
\par\noindent\hangindent=1em \isn{c3x\_fkU.c3x\_ConL\_gen}, p.~\pageref{st:c3x-ConL-gen}; App.~\ref{app:fam-family}
\par\noindent\hangindent=1em \isn{c3x\_trG.c3x\_DI}, p.~\pageref{st:c3x-DI}; \S\ref{app:lvl-cnf}
\par\noindent\hangindent=1em \isn{sri\_host.c3x\_entB\_bnd\_mono}, p.~\pageref{st:c3x-entB-bnd-mono}; App.~\ref{app:lvl-top}
\par\noindent\hangindent=1em \isn{c3x\_chkD.c3x\_faithfulD}, p.~\pageref{st:c3x-faithfulD}; App.~\ref{app:lvl-top}
\par\noindent\hangindent=1em \isn{c3x\_fkU\_of\_fk0}, p.~\pageref{st:c3x-fkU-of-fk0}; App.~\ref{app:tr-conIGA}
\par\noindent\hangindent=1em \isn{c3x\_ix.c3x\_gfixH\_GX}, p.~\pageref{st:c3x-gfixH-GX}; App.~\ref{app:tr-conIGA}
\par\noindent\hangindent=1em \isn{sri\_tab\_re.c3x\_hostLg\_faithful}, p.~\pageref{st:c3x-hostLg-faithful}; App.~\ref{app:tr-conIGA}
\par\noindent\hangindent=1em \isn{sri\_tab\_re.c3x\_hostLg\_faithful\_fin}, p.~\pageref{st:c3x-hostLg-faithful-fin+1}; \ref{lem:faithful}
\par\noindent\hangindent=1em \isn{sri\_tab\_re.c3x\_hostLg\_fires\_iff}, p.~\pageref{st:c3x-hostLg-fires-iff}; App.~\ref{app:tr-conIGA}
\par\noindent\hangindent=1em \isn{sri\_tab\_re.c3x\_hostLG\_iff\_bnd}, p.~\pageref{st:c3x-hostLG-iff-bnd}; App.~\ref{app:lvl-top}
\par\noindent\hangindent=1em \isn{sri\_tab\_re.c3x\_hostLg\_LX}, p.~\pageref{st:c3x-hostLg-LX}; App.~\ref{app:tr-conIGA}
\par\noindent\hangindent=1em \isn{sri\_tab\_re.c3x\_hostLx\_faithful}, p.~\pageref{st:c3x-hostLx-faithful}; App.~\ref{app:tr-conIGA}
\par\noindent\hangindent=1em \isn{sri\_tab\_re.c3x\_hostLx\_fires\_iff}, p.~\pageref{st:c3x-hostLx-fires-iff}; App.~\ref{app:lvl-top}
\par\noindent\hangindent=1em \isn{c3x\_pair.c3x\_incl}, p.~\pageref{st:c3x-incl}; App.~\ref{app:fam-family}
\par\noindent\hangindent=1em \isn{c3x\_ix}, locale, assumption or constant; \ref{thm:g2}
\par\noindent\hangindent=1em \isn{sri\_tab.c3x\_ix\_fin}, p.~\pageref{st:c3x-ix-fin}; \ref{thm:g2}
\par\noindent\hangindent=1em \isn{c3x\_trc.c3x\_NA\_spT}, p.~\pageref{st:c3x-NA-spT}; App.~\ref{app:fam-family}
\par\noindent\hangindent=1em \isn{sgf\_host.c3x\_pair\_sub}, p.~\pageref{st:c3x-pair-sub}; App.~\ref{app:fam-family}
\par\noindent\hangindent=1em \isn{c3x\_trc.c3x\_riCO\_split}, p.~\pageref{st:c3x-riCO-split}; App.~\ref{app:fam-family}
\par\noindent\hangindent=1em \isn{c3x\_fkU.c3x\_snd\_hostL}, p.~\pageref{st:c3x-snd-hostL}; App.~\ref{app:fam-family}
\par\noindent\hangindent=1em \isn{c3x\_fkU.c3x\_snd\_hostLI}, p.~\pageref{st:c3x-snd-hostLI}; App.~\ref{app:fam-family}
\par\noindent\hangindent=1em \isn{c3x\_fkS.c3x\_snd\_sriE}, p.~\pageref{st:c3x-snd-sriE}; App.~\ref{app:fam-family}
\par\noindent\hangindent=1em \isn{c3x\_fkS.c3x\_snd\_sriI}, p.~\pageref{st:c3x-snd-sriI}; App.~\ref{app:fam-family}
\par\noindent\hangindent=1em \isn{c3x\_tr.c3x\_tr\_ind}, p.~\pageref{st:c3x-tr-ind}; App.~\ref{app:fam-family}
\par\noindent\hangindent=1em \isn{rga.c3xF\_def}, p.~\pageref{st:c3xF-def}; \S\ref{sec:level}
\par\noindent\hangindent=1em \isn{rga.c3xPhi\_def}, p.~\pageref{st:c3xPhi-def}; \ref{thm:family}
\par\noindent\hangindent=1em \isn{rga.c3xTr\_def}, p.~\pageref{st:c3xTr-def}; \ref{thm:family}
\par\noindent\hangindent=1em \isn{rga.c3xTr\_Nil}, p.~\pageref{st:c3xTr-Nil}; App.~\ref{app:fam-family}
\par\noindent\hangindent=1em \isn{rga.cEq01\_def}, p.~\pageref{st:cEq01-def}; \ref{thm:conIGA}
\par\noindent\hangindent=1em \isn{rga.cert\_sem\_gap}, p.~\pageref{st:cert-sem-gap}; App.~\ref{app:s4-top}
\par\noindent\hangindent=1em \isn{rga.chkG\_iChkD\_d3SigmaAt}, p.~\pageref{st:chkG-iChkD-d3SigmaAt}; App.~\ref{app:tr-conIGA}
\par\noindent\hangindent=1em \isn{rga.chkG\_iChkD\_proves\_sf}, p.~\pageref{st:chkG-iChkD-proves-sf}; App.~\ref{app:tr-conIGA}
\par\noindent\hangindent=1em \isn{c3x\_ix.chkSriIB\_correct}, p.~\pageref{st:chkSriIB-correct}; App.~\ref{app:lvl-top}
\par\noindent\hangindent=1em \isn{rga.cmp\_eq\_num}, p.~\pageref{st:cmp-eq-num}; App.~\ref{app:mech}
\par\noindent\hangindent=1em \isn{rga.ConIGA\_def}, p.~\pageref{st:ConIGA-def}; \ref{thm:conIGA}
\par\noindent\hangindent=1em \isn{g2\_syn.ConT\_def}, p.~\pageref{st:ConT-def}; App.~\ref{app:tr-conIGA}
\par\noindent\hangindent=1em \isn{rga.cv5\_consistent}, p.~\pageref{st:cv5-consistent}; \S\ref{sec:interp}
\par\noindent\hangindent=1em \isn{rga.cv5\_interp\_AE}, p.~\pageref{st:cv5-interp-AE}; \S\ref{sec:interp}
\par\noindent\hangindent=1em \isn{rga.cv5\_interp\_dar}, p.~\pageref{st:cv5-interp-dar}; \S\ref{sec:interp}
\par\noindent\hangindent=1em \isn{rga.cv5\_Kd\_read}, p.~\pageref{st:cv5-Kd-read}; \S\ref{sec:interp}
\par\noindent\hangindent=1em \isn{rga.cv5\_Ld\_read}, p.~\pageref{st:cv5-Ld-read}; \S\ref{sec:interp}
\par\noindent\hangindent=1em \isn{rga.cv5\_Sd\_read}, p.~\pageref{st:cv5-Sd-read}; \S\ref{sec:interp}
\par\noindent\hangindent=1em \isn{rga.cv5\_specp\_ok}, p.~\pageref{st:cv5-specp-ok}; \S\ref{sec:interp}
\par\noindent\hangindent=1em \isn{rga.cv5p\_W1}, p.~\pageref{st:cv5p-W1}; \S\ref{sec:interp}
\par\noindent\hangindent=1em \isn{rga.cv5p\_W2\_x}, p.~\pageref{st:cv5p-W2-x}; \S\ref{sec:interp}
\par\noindent\hangindent=1em \isn{rga.cv5p\_W\_inv}, p.~\pageref{st:cv5p-W-inv}; \S\ref{sec:interp}
\par\noindent\hangindent=1em \isn{c3x\_cnvG.cvg\_closure}, p.~\pageref{st:cvg-closure}; App.~\ref{app:fam-family}
\par\noindent\hangindent=1em \isn{sgf\_host.cvg\_cnvG\_finS}, p.~\pageref{st:cvg-cnvG-finS}; App.~\ref{app:fam-family}
\par\noindent\hangindent=1em \isn{c3x\_cnvG.cvg\_motive}, p.~\pageref{st:cvg-motive}; App.~\ref{app:fam-family}
\par\noindent\hangindent=1em \isn{c3x\_trcCG.cvg\_riCOsp\_spT}, p.~\pageref{st:cvg-riCOsp-spT}; App.~\ref{app:fam-family}
\par\noindent\hangindent=1em \isn{c3x\_cnvG.cvg\_transfer}, p.~\pageref{st:cvg-transfer}; \ref{thm:family}
\par\noindent\hangindent=1em \isn{g2\_ent.D3\_entT}, p.~\pageref{st:D3-entT}; App.~\ref{app:tr-conIGA}
\par\noindent\hangindent=1em \isn{g2\_ent.D3G\_entT}, p.~\pageref{st:D3G-entT}; App.~\ref{app:tr-conIGA}
\par\noindent\hangindent=1em \isn{g2\_ent.ent\_necT}, p.~\pageref{st:ent-necT}; App.~\ref{app:tr-conIGA}
\par\noindent\hangindent=1em \isn{g2\_ent.expl\_entT}, p.~\pageref{st:expl-entT}; App.~\ref{app:tr-conIGA}
\par\noindent\hangindent=1em \isn{rga.fcw\_tblWG\_IGA}, p.~\pageref{st:fcw-tblWG-IGA}; \ref{prop:rfn}, App.~\ref{app:tr-conIGA}
\par\noindent\hangindent=1em \isn{gcalc\_gfix.g\_accbiv\_of\_WF\_gamma0}, p.~\pageref{st:g-accbiv-of-WF-gamma0}; App.~\ref{app:veb}
\par\noindent\hangindent=1em \isn{rga.G\_cut1M\_chk}, p.~\pageref{st:G-cut1M-chk}; App.~\ref{app:tr-conIGA}
\par\noindent\hangindent=1em \isn{rga.G\_goedelE\_chk}, p.~\pageref{st:G-goedelE-chk}; App.~\ref{app:tr-conIGA}
\par\noindent\hangindent=1em \isn{gcalc\_gfix.g\_WF\_gamma0\_of\_accbiv}, p.~\pageref{st:g-WF-gamma0-of-accbiv}; App.~\ref{app:veb}
\par\noindent\hangindent=1em \isn{rga.gd\_all}, p.~\pageref{st:gd-all}; \ref{def:gd}
\par\noindent\hangindent=1em \isn{rga.gd\_eq}, p.~\pageref{st:gd-eq}; \ref{def:gd}
\par\noindent\hangindent=1em \isn{rga.gd\_eqn}, p.~\pageref{st:gd-eqn}; \ref{def:gd}
\par\noindent\hangindent=1em \isn{rga.gd\_eqs}, p.~\pageref{st:gd-eqs}; \ref{def:gd}
\par\noindent\hangindent=1em \isn{rga.gd\_inst}, p.~\pageref{st:gd-inst}; \ref{def:gd}
\par\noindent\hangindent=1em \isn{rga.gd\_lt}, p.~\pageref{st:gd-lt}; \ref{def:gd}
\par\noindent\hangindent=1em \isn{rga.gd\_ltn}, p.~\pageref{st:gd-ltn}; \ref{def:gd}
\par\noindent\hangindent=1em \isn{rga.gd\_opr}, p.~\pageref{st:gd-opr}; \ref{def:gd}
\par\noindent\hangindent=1em \isn{rga.gd\_sp}, p.~\pageref{st:gd-sp}; \ref{def:gd}
\par\noindent\hangindent=1em \isn{rga.gd\_var}, p.~\pageref{st:gd-var}; \ref{def:gd}
\par\noindent\hangindent=1em \isn{gi.gi\_acc\_iff\_below\_pw}, p.~\pageref{st:gi-acc-iff-below-pw}; \S\ref{sec:bg}, \S\ref{sec:interp}
\par\noindent\hangindent=1em \isn{gi.gi\_ConPA}, p.~\pageref{st:gi-ConPA}; \S\ref{sec:intro}
\par\noindent\hangindent=1em \isn{gi.gi\_ConPA\_relative}, p.~\pageref{st:gi-ConPA-relative}; \S\ref{sec:intro}, \S\ref{sec:cmp-con}
\par\noindent\hangindent=1em \isn{gcalc\_gfix.gi\_embed}, p.~\pageref{st:gi-embed}; App.~\ref{app:s4-top}
\par\noindent\hangindent=1em \isn{rga.gi\_goedel2\_ConIGA}, p.~\pageref{st:gi-goedel2-ConIGA}; \S\ref{sec:bg}, \ref{thm:conIGA}, \ref{prop:rfn}, \ref{cor:notdecided}, \S\ref{sec:cmp-con}
\par\noindent\hangindent=1em \isn{gi.gi\_not\_AccBiv}, p.~\pageref{st:gi-not-AccBiv}; App.~\ref{app:veb}
\par\noindent\hangindent=1em \isn{gi.gi\_not\_WF\_above\_pw}, p.~\pageref{st:gi-not-WF-above-pw}; App.~\ref{app:veb}
\par\noindent\hangindent=1em \isn{gi.gi\_not\_WF\_gamma0}, p.~\pageref{st:gi-not-WF-gamma0}; \S\ref{sec:bg}, \ref{thm:veblen}, \ref{cor:notdecided}
\par\noindent\hangindent=1em \isn{gi.gi\_not\_WF\_of\_emb}, p.~\pageref{st:gi-not-WF-of-emb}; \ref{thm:four}
\par\noindent\hangindent=1em \isn{gi.gi\_stage\_sound\_below\_pw}, p.~\pageref{st:gi-stage-sound-below-pw}; App.~\ref{app:veb}
\par\noindent\hangindent=1em \isn{gi.gi\_WF\_gamma0\_of\_bivalence}, p.~\pageref{st:gi-WF-gamma0-of-bivalence}; App.~\ref{app:veb}
\par\noindent\hangindent=1em \isn{gi.gi\_WF\_omega}, p.~\pageref{st:gi-WF-omega}; \S\ref{sec:worked}
\par\noindent\hangindent=1em \isn{giv\_calc.giv\_WF\_gamma0}, p.~\pageref{st:giv-WF-gamma0}; App.~\ref{app:veb}
\par\noindent\hangindent=1em \isn{giv\_calc.giv\_WF\_gamma0\_price}, p.~\pageref{st:giv-WF-gamma0-price}; App.~\ref{app:veb}
\par\noindent\hangindent=1em \isn{g2\_con.goedel1}, p.~\pageref{st:goedel1}; App.~\ref{app:tr-conIGA}
\par\noindent\hangindent=1em \isn{g2\_con.goedel2\_textbook}, p.~\pageref{st:goedel2-textbook}; App.~\ref{app:tr-conIGA}
\par\noindent\hangindent=1em \isn{g2\_acc.goedelGT\_refutes}, p.~\pageref{st:goedelGT-refutes}; App.~\ref{app:tr-conIGA}
\par\noindent\hangindent=1em \isn{g2\_ent.goedelGT\_under\_ConT\_textbook}, p.~\pageref{st:goedelGT-under-ConT-textbook}; App.~\ref{app:tr-conIGA}
\par\noindent\hangindent=1em \isn{g2\_syn.goedelST\_eq}, p.~\pageref{st:goedelST-eq}; App.~\ref{app:tr-conIGA}
\par\noindent\hangindent=1em \isn{g2\_syn.goedelT\_diag\_ent}, p.~\pageref{st:goedelT-diag-ent}; App.~\ref{app:tr-conIGA}
\par\noindent\hangindent=1em \isn{g2\_syn.goedelT\_diag\_neg\_ent}, p.~\pageref{st:goedelT-diag-neg-ent}; App.~\ref{app:tr-conIGA}
\par\noindent\hangindent=1em \isn{rga.gz\_prog\_stepR}, p.~\pageref{st:gz-prog-stepR}; App.~\ref{app:cmp-top}
\par\noindent\hangindent=1em \isn{rga.gzA\_con\_of\_GTI\_hyp}, p.~\pageref{st:gzA-con-of-GTI-hyp}; App.~\ref{app:cmp-top}
\par\noindent\hangindent=1em \isn{g2t.hg2\_acc}, p.~\pageref{st:hg2-acc}; App.~\ref{app:tr-conIGA}
\par\noindent\hangindent=1em \isn{g2t.hg2\_chk\_cut1M}, p.~\pageref{st:hg2-chk-cut1M}; App.~\ref{app:tr-conIGA}
\par\noindent\hangindent=1em \isn{g2t.hg2\_chk\_d3}, p.~\pageref{st:hg2-chk-d3}; App.~\ref{app:tr-conIGA}
\par\noindent\hangindent=1em \isn{g2t.hg2\_chk\_dec}, p.~\pageref{st:hg2-chk-dec}; App.~\ref{app:tr-conIGA}
\par\noindent\hangindent=1em \isn{g2t.hg2\_chk\_goedelE}, p.~\pageref{st:hg2-chk-goedelE}; App.~\ref{app:tr-conIGA}
\par\noindent\hangindent=1em \isn{g2t.hg2\_chk\_proves\_sf}, p.~\pageref{st:hg2-chk-proves-sf}; App.~\ref{app:tr-conIGA}
\par\noindent\hangindent=1em \isn{g2t.hg2\_ent\_axioms}, p.~\pageref{st:hg2-ent-axioms}; App.~\ref{app:tr-conIGA}
\par\noindent\hangindent=1em \isn{sri\_host.hg2\_filt\_empty}, p.~\pageref{st:hg2-filt-empty}; App.~\ref{app:tr-conIGA}
\par\noindent\hangindent=1em \isn{sri\_host.hg2\_filt\_le}, p.~\pageref{st:hg2-filt-le}; App.~\ref{app:tr-conIGA}
\par\noindent\hangindent=1em \isn{sri\_host.hg2\_filt\_prf}, p.~\pageref{st:hg2-filt-prf}; App.~\ref{app:tr-conIGA}
\par\noindent\hangindent=1em \isn{sri\_host.hg2\_filt\_strip}, p.~\pageref{st:hg2-filt-strip}; App.~\ref{app:tr-conIGA}
\par\noindent\hangindent=1em \isn{gcalc.hg2\_filter\_strip}, p.~\pageref{st:hg2-filter-strip}; App.~\ref{app:tr-conIGA}
\par\noindent\hangindent=1em \isn{g2t.hg2\_goedel2}, p.~\pageref{st:hg2-goedel2}; \ref{thm:g2}
\par\noindent\hangindent=1em \isn{sri\_tab\_re.hg2\_goedel2\_fin}, p.~\pageref{st:hg2-goedel2-fin+1}; \ref{thm:g2}, \ref{thm:lane}
\par\noindent\hangindent=1em \isn{sri\_tab\_re.hg2\_goedel2\_host}, p.~\pageref{st:hg2-goedel2-host}; \ref{thm:g2}, \S\ref{sec:family}
\par\noindent\hangindent=1em \isn{sri\_tab\_re.hg2\_goedel2\_internal\_host}, p.~\pageref{st:hg2-goedel2-internal-host}; App.~\ref{app:tr-conIGA}
\par\noindent\hangindent=1em \isn{sri\_tab\_re.hg2\_goedel2\_sentence\_host}, p.~\pageref{st:hg2-goedel2-sentence-host}; App.~\ref{app:tr-conIGA}
\par\noindent\hangindent=1em \isn{sri\_tab\_re.hg2\_host\_g2t}, p.~\pageref{st:hg2-host-g2t}; App.~\ref{app:tr-conIGA}
\par\noindent\hangindent=1em \isn{g2t.hg2\_syn}, p.~\pageref{st:hg2-syn}; App.~\ref{app:tr-conIGA}
\par\noindent\hangindent=1em \isn{sri\_tab\_rev.hgt\_goedel2\_ix}, p.~\pageref{st:hgt-goedel2-ix}; \ref{thm:g2}
\par\noindent\hangindent=1em \isn{sri\_tab\_rev.hgt\_goedel2\_tab}, p.~\pageref{st:hgt-goedel2-tab}; \ref{thm:g2}
\par\noindent\hangindent=1em \isn{sri\_tab\_re.hgt\_ix\_ex}, p.~\pageref{st:hgt-ix-ex}; \ref{thm:g2}
\par\noindent\hangindent=1em \isn{rga.hgt\_P0\_goedel2}, p.~\pageref{st:hgt-P0-goedel2}; \ref{thm:cderive}
\par\noindent\hangindent=1em \isn{rga.hgt\_Q\_goedel2}, p.~\pageref{st:hgt-Q-goedel2}; \ref{thm:cderive}
\par\noindent\hangindent=1em \isn{rga.hgt\_rku\_goedel2}, p.~\pageref{st:hgt-rku-goedel2}; \ref{thm:cderive}
\par\noindent\hangindent=1em \isn{rga.hostL\_drv}, p.~\pageref{st:hostL-drv}; App.~\ref{app:tr-conIGA}
\par\noindent\hangindent=1em \isn{rga.HypT\_def}, p.~\pageref{st:HypT-def}; \ref{thm:conIGA}
\par\noindent\hangindent=1em \isn{rga.iChkD\_def}, p.~\pageref{st:iChkD-def}; \ref{prop:rfn}
\par\noindent\hangindent=1em \isn{rga.iChkI\_faithful}, p.~\pageref{st:iChkI-faithful}; App.~\ref{app:tr-conIGA}
\par\noindent\hangindent=1em \isn{id1\_ax}, locale, assumption or constant; \S\ref{sec:cmp-term}
\par\noindent\hangindent=1em \isn{id1\_ax\_Refl}, p.~\pageref{st:id1-ax-Refl}; \S\ref{app:cmp-id1}
\par\noindent\hangindent=1em \isn{id1\_B87\_shift}, p.~\pageref{st:id1-B87-shift}; \S\ref{sec:cmp-term}
\par\noindent\hangindent=1em \isn{id1\_B87\_shift\_pl1}, p.~\pageref{st:id1-B87-shift-pl1}; \S\ref{app:cmp-id1}
\par\noindent\hangindent=1em \isn{id1\_B87S}, locale, assumption or constant; \S\ref{app:cmp-id1}
\par\noindent\hangindent=1em \isn{id1\_B87T}, locale, assumption or constant; \S\ref{app:cmp-id1}
\par\noindent\hangindent=1em \isn{id1\_fm}, locale, assumption or constant; \S\ref{app:cmp-id1}
\par\noindent\hangindent=1em \isn{id1\_len}, locale, assumption or constant; \S\ref{app:cmp-id1}
\par\noindent\hangindent=1em \isn{id1\_LNp}, locale, assumption or constant; \S\ref{app:cmp-id1}
\par\noindent\hangindent=1em \isn{id1\_neg}, locale, assumption or constant; \S\ref{app:cmp-id1}
\par\noindent\hangindent=1em \isn{id1\_not\_B87}, p.~\pageref{st:id1-not-B87}; \S\ref{sec:cmp-term}
\par\noindent\hangindent=1em \isn{id1\_op}, locale, assumption or constant; \S\ref{app:cmp-id1}
\par\noindent\hangindent=1em \isn{id1\_opwf}, locale, assumption or constant; \S\ref{app:cmp-id1}
\par\noindent\hangindent=1em \isn{id1\_pl1}, locale, assumption or constant; \S\ref{sec:cmp-term}
\par\noindent\hangindent=1em \isn{id1\_pl1\_sound}, p.~\pageref{st:id1-pl1-sound}; \S\ref{sec:cmp-term}
\par\noindent\hangindent=1em \isn{id1\_pos0}, locale, assumption or constant; \S\ref{app:cmp-id1}
\par\noindent\hangindent=1em \isn{id1\_prv}, locale, assumption or constant; \S\ref{sec:cmp-term}
\par\noindent\hangindent=1em \isn{id1\_prv\_consistent}, p.~\pageref{st:id1-prv-consistent}; \S\ref{sec:cmp-term}
\par\noindent\hangindent=1em \isn{id1\_prv\_ctrl}, p.~\pageref{st:id1-prv-ctrl}; \S\ref{sec:cmp-term}
\par\noindent\hangindent=1em \isn{id1\_prv\_mp}, p.~\pageref{st:id1-prv-mp}; \S\ref{app:cmp-id1}
\par\noindent\hangindent=1em \isn{id1\_prv\_sent\_ctrl}, p.~\pageref{st:id1-prv-sent-ctrl}; \S\ref{sec:cmp-term}
\par\noindent\hangindent=1em \isn{id1\_RB87}, locale, assumption or constant; \S\ref{app:cmp-id1}
\par\noindent\hangindent=1em \isn{id1\_rN}, locale, assumption or constant; \S\ref{app:cmp-id1}
\par\noindent\hangindent=1em \isn{id1\_rN\_star}, p.~\pageref{st:id1-rN-star}; \S\ref{app:cmp-id1}
\par\noindent\hangindent=1em \isn{id1\_sent}, locale, assumption or constant; \S\ref{app:cmp-id1}
\par\noindent\hangindent=1em \isn{id1\_sig1}, locale, assumption or constant; \S\ref{app:cmp-id1}
\par\noindent\hangindent=1em \isn{id1\_star}, locale, assumption or constant; \S\ref{app:cmp-id1}
\par\noindent\hangindent=1em \isn{id1\_star\_N}, p.~\pageref{st:id1-star-N}; \S\ref{app:cmp-id1}
\par\noindent\hangindent=1em \isn{id1\_star\_N\_cex}, p.~\pageref{st:id1-star-N-cex}; \S\ref{app:cmp-id1}
\par\noindent\hangindent=1em \isn{id1\_tcl}, locale, assumption or constant; \S\ref{app:cmp-id1}
\par\noindent\hangindent=1em \isn{id1\_thm40}, p.~\pageref{st:id1-thm40}; \S\ref{sec:cmp-term}
\par\noindent\hangindent=1em \isn{id1\_tm}, locale, assumption or constant; \S\ref{app:cmp-id1}
\par\noindent\hangindent=1em \isn{id1\_true}, locale, assumption or constant; \S\ref{app:cmp-id1}
\par\noindent\hangindent=1em \isn{id1g\_add}, locale, assumption or constant; \S\ref{app:cmp-id1}
\par\noindent\hangindent=1em \isn{id1g\_ll}, locale, assumption or constant; \S\ref{app:cmp-id1}
\par\noindent\hangindent=1em \isn{id1i\_arr}, locale, assumption or constant; \S\ref{app:cmp-id1}
\par\noindent\hangindent=1em \isn{id1i\_arr9}, p.~\pageref{st:id1i-arr9}; \S\ref{app:cmp-id1}
\par\noindent\hangindent=1em \isn{id1i\_ax\_ind}, p.~\pageref{st:id1i-ax-ind}; \S\ref{app:cmp-id1}
\par\noindent\hangindent=1em \isn{id1i\_ax\_leib}, p.~\pageref{st:id1i-ax-leib}; \S\ref{app:cmp-id1}
\par\noindent\hangindent=1em \isn{id1i\_ax\_p1}, p.~\pageref{st:id1i-ax-p1}; \S\ref{app:cmp-id1}
\par\noindent\hangindent=1em \isn{id1i\_ax\_p2}, p.~\pageref{st:id1i-ax-p2}; \S\ref{app:cmp-id1}
\par\noindent\hangindent=1em \isn{id1i\_ax\_qfR}, p.~\pageref{st:id1i-ax-qfR}; \S\ref{app:cmp-id1}
\par\noindent\hangindent=1em \isn{id1i\_bas}, locale, assumption or constant; \S\ref{app:cmp-id1}
\par\noindent\hangindent=1em \isn{id1i\_cstage}, p.~\pageref{st:id1i-cstage}; \S\ref{app:cmp-id1}
\par\noindent\hangindent=1em \isn{id1i\_cuts}, p.~\pageref{st:id1i-cuts}; \S\ref{app:cmp-id1}
\par\noindent\hangindent=1em \isn{id1i\_D}, locale, assumption or constant; \S\ref{app:cmp-id1}
\par\noindent\hangindent=1em \isn{id1i\_D0}, locale, assumption or constant; \S\ref{app:cmp-id1}
\par\noindent\hangindent=1em \isn{id1i\_inv}, p.~\pageref{st:id1i-inv}; \S\ref{app:cmp-id1}
\par\noindent\hangindent=1em \isn{id1i\_kb}, locale, assumption or constant; \S\ref{app:cmp-id1}
\par\noindent\hangindent=1em \isn{id1i\_kG}, locale, assumption or constant; \S\ref{app:cmp-id1}
\par\noindent\hangindent=1em \isn{id1i\_l410}, p.~\pageref{st:id1i-l410}; \S\ref{app:cmp-id1}
\par\noindent\hangindent=1em \isn{id1i\_l411}, p.~\pageref{st:id1i-l411}; \S\ref{app:cmp-id1}
\par\noindent\hangindent=1em \isn{id1i\_l411\_1}, p.~\pageref{st:id1i-l411-1}; \S\ref{app:cmp-id1}
\par\noindent\hangindent=1em \isn{id1i\_l412}, p.~\pageref{st:id1i-l412}; \S\ref{app:cmp-id1}
\par\noindent\hangindent=1em \isn{id1i\_l412\_gen}, p.~\pageref{st:id1i-l412-gen}; \S\ref{app:cmp-id1}
\par\noindent\hangindent=1em \isn{id1i\_l413}, p.~\pageref{st:id1i-l413}; \S\ref{app:cmp-id1}
\par\noindent\hangindent=1em \isn{id1i\_l414}, p.~\pageref{st:id1i-l414}; \S\ref{app:cmp-id1}
\par\noindent\hangindent=1em \isn{id1i\_l414\_1}, p.~\pageref{st:id1i-l414-1}; \S\ref{app:cmp-id1}
\par\noindent\hangindent=1em \isn{id1i\_l41a}, p.~\pageref{st:id1i-l41a}; \S\ref{app:cmp-id1}
\par\noindent\hangindent=1em \isn{id1i\_l41b}, p.~\pageref{st:id1i-l41b}; \S\ref{app:cmp-id1}
\par\noindent\hangindent=1em \isn{id1i\_l42a}, p.~\pageref{st:id1i-l42a}; \S\ref{app:cmp-id1}
\par\noindent\hangindent=1em \isn{id1i\_l42b}, p.~\pageref{st:id1i-l42b}; \S\ref{app:cmp-id1}
\par\noindent\hangindent=1em \isn{id1i\_l42c}, p.~\pageref{st:id1i-l42c}; \S\ref{app:cmp-id1}
\par\noindent\hangindent=1em \isn{id1i\_l43\_all}, p.~\pageref{st:id1i-l43-all}; \S\ref{app:cmp-id1}
\par\noindent\hangindent=1em \isn{id1i\_l43\_and1}, p.~\pageref{st:id1i-l43-and1}; \S\ref{app:cmp-id1}
\par\noindent\hangindent=1em \isn{id1i\_l43\_and2}, p.~\pageref{st:id1i-l43-and2}; \S\ref{app:cmp-id1}
\par\noindent\hangindent=1em \isn{id1i\_l44}, p.~\pageref{st:id1i-l44}; \S\ref{app:cmp-id1}
\par\noindent\hangindent=1em \isn{id1i\_l45}, p.~\pageref{st:id1i-l45}; \S\ref{app:cmp-id1}
\par\noindent\hangindent=1em \isn{id1i\_l45\_it}, p.~\pageref{st:id1i-l45-it}; \S\ref{app:cmp-id1}
\par\noindent\hangindent=1em \isn{id1i\_l46}, p.~\pageref{st:id1i-l46}; \S\ref{app:cmp-id1}
\par\noindent\hangindent=1em \isn{id1i\_l47}, p.~\pageref{st:id1i-l47}; \S\ref{app:cmp-id1}
\par\noindent\hangindent=1em \isn{id1i\_l47\_gen}, p.~\pageref{st:id1i-l47-gen}; \S\ref{app:cmp-id1}
\par\noindent\hangindent=1em \isn{id1i\_l48}, p.~\pageref{st:id1i-l48}; \S\ref{app:cmp-id1}
\par\noindent\hangindent=1em \isn{id1i\_l49a}, p.~\pageref{st:id1i-l49a}; \S\ref{app:cmp-id1}
\par\noindent\hangindent=1em \isn{id1i\_l49b}, p.~\pageref{st:id1i-l49b}; \S\ref{app:cmp-id1}
\par\noindent\hangindent=1em \isn{id1i\_numN\_kb}, p.~\pageref{st:id1i-numN-kb}; \S\ref{app:cmp-id1}
\par\noindent\hangindent=1em \isn{id1i\_numN\_v}, p.~\pageref{st:id1i-numN-v}; \S\ref{app:cmp-id1}
\par\noindent\hangindent=1em \isn{id1i\_Om\_dom}, p.~\pageref{st:id1i-Om-dom}; \S\ref{app:cmp-id1}
\par\noindent\hangindent=1em \isn{id1i\_Om\_fs}, p.~\pageref{st:id1i-Om-fs}; \S\ref{app:cmp-id1}
\par\noindent\hangindent=1em \isn{id1i\_prop1}, p.~\pageref{st:id1i-prop1}; \S\ref{app:cmp-id1}
\par\noindent\hangindent=1em \isn{id1i\_prop2}, p.~\pageref{st:id1i-prop2}; \S\ref{app:cmp-id1}
\par\noindent\hangindent=1em \isn{id1i\_prop2\_0}, p.~\pageref{st:id1i-prop2-0}; \S\ref{app:cmp-id1}
\par\noindent\hangindent=1em \isn{id1s\_l31a}, p.~\pageref{st:id1s-l31a}; \S\ref{app:cmp-id1}
\par\noindent\hangindent=1em \isn{id1s\_l38b}, p.~\pageref{st:id1s-l38b}; \S\ref{app:cmp-id1}
\par\noindent\hangindent=1em \isn{id1s\_le}, locale, assumption or constant; \S\ref{app:cmp-id1}
\par\noindent\hangindent=1em \isn{idu\_B87SU}, locale, assumption or constant; \S\ref{app:cmp-idv}
\par\noindent\hangindent=1em \isn{idu\_B87TU}, locale, assumption or constant; \S\ref{app:cmp-idv}
\par\noindent\hangindent=1em \isn{idu\_not\_B87U}, p.~\pageref{st:idu-not-B87U}; \S\ref{sec:cmp-term}
\par\noindent\hangindent=1em \isn{idu\_not\_descU}, p.~\pageref{st:idu-not-descU}; \S\ref{sec:cmp-wfw}
\par\noindent\hangindent=1em \isn{idu\_not\_TI\_U}, p.~\pageref{st:idu-not-TI-U}; \S\ref{sec:cmp-wfw}
\par\noindent\hangindent=1em \isn{idu\_prv}, locale, assumption or constant; \S\ref{sec:cmp-term}
\par\noindent\hangindent=1em \isn{idu\_TI\_B87}, p.~\pageref{st:idu-TI-B87}; \S\ref{app:cmp-idv}
\par\noindent\hangindent=1em \isn{idu\_W}, p.~\pageref{st:idu-W}; \S\ref{sec:cmp-wfw}
\par\noindent\hangindent=1em \isn{idv\_AE\_mono}, p.~\pageref{st:idv-AE-mono}; \S\ref{app:cmp-idv}
\par\noindent\hangindent=1em \isn{idv\_allc\_kb}, p.~\pageref{st:idv-allc-kb}; \S\ref{app:cmp-idv}
\par\noindent\hangindent=1em \isn{idv\_arr}, locale, assumption or constant; \S\ref{app:cmp-idv}
\par\noindent\hangindent=1em \isn{idv\_ax}, locale, assumption or constant; \S\ref{sec:cmp-term}
\par\noindent\hangindent=1em \isn{idv\_ax\_ind}, p.~\pageref{st:idv-ax-ind}; \S\ref{app:cmp-idv}
\par\noindent\hangindent=1em \isn{idv\_ax\_LID}, p.~\pageref{st:idv-ax-LID}; \S\ref{app:cmp-idv}
\par\noindent\hangindent=1em \isn{idv\_ax\_p1}, p.~\pageref{st:idv-ax-p1}; \S\ref{app:cmp-idv}
\par\noindent\hangindent=1em \isn{idv\_ax\_p2}, p.~\pageref{st:idv-ax-p2}; \S\ref{app:cmp-idv}
\par\noindent\hangindent=1em \isn{idv\_ax\_pair\_Q}, p.~\pageref{st:idv-ax-pair-Q}; \S\ref{app:cmp-idv}
\par\noindent\hangindent=1em \isn{idv\_ax\_qfR}, p.~\pageref{st:idv-ax-qfR}; \S\ref{app:cmp-idv}
\par\noindent\hangindent=1em \isn{idv\_ax\_sent}, p.~\pageref{st:idv-ax-sent}; \S\ref{app:cmp-idv}
\par\noindent\hangindent=1em \isn{idv\_B87S}, locale, assumption or constant; \S\ref{app:cmp-idv}
\par\noindent\hangindent=1em \isn{idv\_B87T}, locale, assumption or constant; \S\ref{app:cmp-idv}
\par\noindent\hangindent=1em \isn{idv\_bas}, locale, assumption or constant; \S\ref{app:cmp-idv}
\par\noindent\hangindent=1em \isn{idv\_bh\_desc}, p.~\pageref{st:idv-bh-desc}; \S\ref{sec:cmp-wfk}
\par\noindent\hangindent=1em \isn{idv\_cstage}, p.~\pageref{st:idv-cstage}; \S\ref{app:cmp-idv}
\par\noindent\hangindent=1em \isn{idv\_cuts}, p.~\pageref{st:idv-cuts}; \S\ref{app:cmp-idv}
\par\noindent\hangindent=1em \isn{idv\_D}, locale, assumption or constant; \S\ref{app:cmp-idv}
\par\noindent\hangindent=1em \isn{idv\_D\_unf}, p.~\pageref{st:idv-D-unf}; \S\ref{app:cmp-idv}
\par\noindent\hangindent=1em \isn{idv\_Dp}, locale, assumption or constant; \S\ref{app:cmp-idv}
\par\noindent\hangindent=1em \isn{idv\_eq\_kb}, p.~\pageref{st:idv-eq-kb}; \S\ref{app:cmp-idv}
\par\noindent\hangindent=1em \isn{idv\_F0}, locale, assumption or constant; \S\ref{app:cmp-idv}
\par\noindent\hangindent=1em \isn{idv\_fm}, locale, assumption or constant; \S\ref{app:cmp-idv}
\par\noindent\hangindent=1em \isn{idv\_G\_inst}, p.~\pageref{st:idv-G-inst}; \S\ref{app:cmp-idv}
\par\noindent\hangindent=1em \isn{idv\_inv}, p.~\pageref{st:idv-inv}; \S\ref{app:cmp-idv}
\par\noindent\hangindent=1em \isn{idv\_inv\_or}, p.~\pageref{st:idv-inv-or}; \S\ref{app:cmp-idv}
\par\noindent\hangindent=1em \isn{idv\_kb}, locale, assumption or constant; \S\ref{app:cmp-idv}
\par\noindent\hangindent=1em \isn{idv\_kG}, locale, assumption or constant; \S\ref{app:cmp-idv}
\par\noindent\hangindent=1em \isn{idv\_kG\_star}, p.~\pageref{st:idv-kG-star}; \S\ref{app:cmp-idv}
\par\noindent\hangindent=1em \isn{idv\_l410}, p.~\pageref{st:idv-l410}; \S\ref{app:cmp-idv}
\par\noindent\hangindent=1em \isn{idv\_l410\_Pl}, p.~\pageref{st:idv-l410-Pl}; \S\ref{app:cmp-idv}
\par\noindent\hangindent=1em \isn{idv\_l411}, p.~\pageref{st:idv-l411}; \S\ref{app:cmp-idv}
\par\noindent\hangindent=1em \isn{idv\_l412}, p.~\pageref{st:idv-l412}; \S\ref{app:cmp-idv}
\par\noindent\hangindent=1em \isn{idv\_l412\_gen}, p.~\pageref{st:idv-l412-gen}; \S\ref{app:cmp-idv}
\par\noindent\hangindent=1em \isn{idv\_l412\_prop}, p.~\pageref{st:idv-l412-prop}; \S\ref{app:cmp-idv}
\par\noindent\hangindent=1em \isn{idv\_l413}, p.~\pageref{st:idv-l413}; \S\ref{app:cmp-idv}
\par\noindent\hangindent=1em \isn{idv\_l413\_ctrl}, p.~\pageref{st:idv-l413-ctrl}; \S\ref{app:cmp-idv}
\par\noindent\hangindent=1em \isn{idv\_l414}, p.~\pageref{st:idv-l414}; \S\ref{app:cmp-idv}
\par\noindent\hangindent=1em \isn{idv\_l414\_1}, p.~\pageref{st:idv-l414-1}; \S\ref{app:cmp-idv}
\par\noindent\hangindent=1em \isn{idv\_l41a}, p.~\pageref{st:idv-l41a}; \S\ref{app:cmp-idv}
\par\noindent\hangindent=1em \isn{idv\_l41b}, p.~\pageref{st:idv-l41b}; \S\ref{app:cmp-idv}
\par\noindent\hangindent=1em \isn{idv\_l42a}, p.~\pageref{st:idv-l42a}; \S\ref{app:cmp-idv}
\par\noindent\hangindent=1em \isn{idv\_l42b}, p.~\pageref{st:idv-l42b}; \S\ref{app:cmp-idv}
\par\noindent\hangindent=1em \isn{idv\_l42c}, p.~\pageref{st:idv-l42c}; \S\ref{app:cmp-idv}
\par\noindent\hangindent=1em \isn{idv\_l43\_all}, p.~\pageref{st:idv-l43-all}; \S\ref{app:cmp-idv}
\par\noindent\hangindent=1em \isn{idv\_l43\_and1}, p.~\pageref{st:idv-l43-and1}; \S\ref{app:cmp-idv}
\par\noindent\hangindent=1em \isn{idv\_l43\_and2}, p.~\pageref{st:idv-l43-and2}; \S\ref{app:cmp-idv}
\par\noindent\hangindent=1em \isn{idv\_l43\_NPl}, p.~\pageref{st:idv-l43-NPl}; \S\ref{app:cmp-idv}
\par\noindent\hangindent=1em \isn{idv\_l43\_Pl}, p.~\pageref{st:idv-l43-Pl}; \S\ref{app:cmp-idv}
\par\noindent\hangindent=1em \isn{idv\_l44}, p.~\pageref{st:idv-l44}; \S\ref{app:cmp-idv}
\par\noindent\hangindent=1em \isn{idv\_l45}, p.~\pageref{st:idv-l45}; \S\ref{app:cmp-idv}
\par\noindent\hangindent=1em \isn{idv\_l45\_it}, p.~\pageref{st:idv-l45-it}; \S\ref{app:cmp-idv}
\par\noindent\hangindent=1em \isn{idv\_l46}, p.~\pageref{st:idv-l46}; \S\ref{app:cmp-idv}
\par\noindent\hangindent=1em \isn{idv\_l46\_ctrl}, p.~\pageref{st:idv-l46-ctrl}; \S\ref{app:cmp-idv}
\par\noindent\hangindent=1em \isn{idv\_l47}, p.~\pageref{st:idv-l47}; \S\ref{app:cmp-idv}
\par\noindent\hangindent=1em \isn{idv\_l47\_gen}, p.~\pageref{st:idv-l47-gen}; \S\ref{app:cmp-idv}
\par\noindent\hangindent=1em \isn{idv\_l48}, p.~\pageref{st:idv-l48}; \S\ref{app:cmp-idv}
\par\noindent\hangindent=1em \isn{idv\_l49a}, p.~\pageref{st:idv-l49a}; \S\ref{app:cmp-idv}
\par\noindent\hangindent=1em \isn{idv\_l49b}, p.~\pageref{st:idv-l49b}; \S\ref{app:cmp-idv}
\par\noindent\hangindent=1em \isn{idv\_Lbh\_rel}, p.~\pageref{st:idv-Lbh-rel}; \S\ref{sec:cmp-wfk}
\par\noindent\hangindent=1em \isn{idv\_len}, locale, assumption or constant; \S\ref{app:cmp-idv}
\par\noindent\hangindent=1em \isn{idv\_LID}, locale, assumption or constant; \S\ref{sec:cmp-term}
\par\noindent\hangindent=1em \isn{idv\_ll\_T}, p.~\pageref{st:idv-ll-T}; \S\ref{app:cmp-idv}
\par\noindent\hangindent=1em \isn{idv\_LNp}, locale, assumption or constant; \S\ref{app:cmp-idv}
\par\noindent\hangindent=1em \isn{idv\_Lo}, locale, assumption or constant; \S\ref{app:cmp-idv}
\par\noindent\hangindent=1em \isn{idv\_ND}, locale, assumption or constant; \S\ref{app:cmp-idv}
\par\noindent\hangindent=1em \isn{idv\_not\_B87}, p.~\pageref{st:idv-not-B87}; \S\ref{sec:cmp-term}
\par\noindent\hangindent=1em \isn{idv\_not\_desc}, p.~\pageref{st:idv-not-desc}; \S\ref{sec:cmp-wfk}
\par\noindent\hangindent=1em \isn{idv\_not\_TI\_lv}, p.~\pageref{st:idv-not-TI-lv}; \S\ref{sec:cmp-wfk}
\par\noindent\hangindent=1em \isn{idv\_not\_TIbh1}, p.~\pageref{st:idv-not-TIbh1}; \S\ref{sec:cmp-wfk}
\par\noindent\hangindent=1em \isn{idv\_op}, locale, assumption or constant; \S\ref{app:cmp-idv}
\par\noindent\hangindent=1em \isn{idv\_opinst}, locale, assumption or constant; \S\ref{app:cmp-idv}
\par\noindent\hangindent=1em \isn{idv\_opwf}, locale, assumption or constant; \S\ref{sec:cmp-term}
\par\noindent\hangindent=1em \isn{idv\_pair}, p.~\pageref{st:idv-pair}; \S\ref{sec:cmp-term}
\par\noindent\hangindent=1em \isn{idv\_pl1}, locale, assumption or constant; \S\ref{sec:cmp-term}
\par\noindent\hangindent=1em \isn{idv\_pl1\_sound}, p.~\pageref{st:idv-pl1-sound}; \S\ref{sec:cmp-term}
\par\noindent\hangindent=1em \isn{idv\_pl\_inst}, p.~\pageref{st:idv-pl-inst}; \S\ref{app:cmp-idv}
\par\noindent\hangindent=1em \isn{idv\_pos}, locale, assumption or constant; \S\ref{app:cmp-idv}
\par\noindent\hangindent=1em \isn{idv\_prl\_step}, p.~\pageref{st:idv-prl-step}; \S\ref{app:cmp-idv}
\par\noindent\hangindent=1em \isn{idv\_prop1}, p.~\pageref{st:idv-prop1}; \S\ref{app:cmp-idv}
\par\noindent\hangindent=1em \isn{idv\_prop2}, p.~\pageref{st:idv-prop2}; \S\ref{app:cmp-idv}
\par\noindent\hangindent=1em \isn{idv\_prop2\_sent}, p.~\pageref{st:idv-prop2-sent}; \S\ref{app:cmp-idv}
\par\noindent\hangindent=1em \isn{idv\_prv}, locale, assumption or constant; \S\ref{sec:cmp-term}
\par\noindent\hangindent=1em \isn{idv\_prv\_ax}, p.~\pageref{st:idv-prv-ax}; \S\ref{app:cmp-idv}
\par\noindent\hangindent=1em \isn{idv\_prv\_consistent}, p.~\pageref{st:idv-prv-consistent}; \S\ref{sec:cmp-term}
\par\noindent\hangindent=1em \isn{idv\_prv\_ctrl}, p.~\pageref{st:idv-prv-ctrl}; \S\ref{sec:cmp-term}
\par\noindent\hangindent=1em \isn{idv\_prv\_cuts}, p.~\pageref{st:idv-prv-cuts}; \S\ref{app:cmp-idv}
\par\noindent\hangindent=1em \isn{idv\_prv\_inst}, p.~\pageref{st:idv-prv-inst}; \S\ref{sec:cmp-term}
\par\noindent\hangindent=1em \isn{idv\_prv\_mono}, p.~\pageref{st:idv-prv-mono}; \S\ref{sec:cmp-term}
\par\noindent\hangindent=1em \isn{idv\_prv\_mp}, p.~\pageref{st:idv-prv-mp}; \S\ref{app:cmp-idv}
\par\noindent\hangindent=1em \isn{idv\_prv\_sent\_ctrl}, p.~\pageref{st:idv-prv-sent-ctrl}; \S\ref{sec:cmp-term}
\par\noindent\hangindent=1em \isn{idv\_prv\_Tot}, p.~\pageref{st:idv-prv-Tot}; \S\ref{sec:cmp-term}
\par\noindent\hangindent=1em \isn{idv\_prv\_Tot\_rec}, p.~\pageref{st:idv-prv-Tot-rec}; \S\ref{app:cmp-idv}
\par\noindent\hangindent=1em \isn{idv\_prv\_Tot\_sub}, p.~\pageref{st:idv-prv-Tot-sub}; \S\ref{app:cmp-idv}
\par\noindent\hangindent=1em \isn{idv\_prv\_Tot\_wit}, p.~\pageref{st:idv-prv-Tot-wit}; \S\ref{app:cmp-idv}
\par\noindent\hangindent=1em \isn{idv\_Q}, locale, assumption or constant; \S\ref{app:cmp-idv}
\par\noindent\hangindent=1em \isn{idv\_RB87}, locale, assumption or constant; \S\ref{app:cmp-idv}
\par\noindent\hangindent=1em \isn{idv\_remark}, p.~\pageref{st:idv-remark}; \S\ref{app:cmp-idv}
\par\noindent\hangindent=1em \isn{idv\_rm0}, p.~\pageref{st:idv-rm0}; \S\ref{app:cmp-idv}
\par\noindent\hangindent=1em \isn{idv\_rN}, locale, assumption or constant; \S\ref{app:cmp-idv}
\par\noindent\hangindent=1em \isn{idv\_shift}, p.~\pageref{st:idv-shift}; \S\ref{sec:cmp-term}
\par\noindent\hangindent=1em \isn{idv\_thm40}, p.~\pageref{st:idv-thm40}; \S\ref{sec:cmp-term}
\par\noindent\hangindent=1em \isn{idv\_thm40\_ctrl}, p.~\pageref{st:idv-thm40-ctrl}; \S\ref{app:cmp-idv}
\par\noindent\hangindent=1em \isn{idv\_TI}, locale, assumption or constant; \S\ref{app:cmp-idv}
\par\noindent\hangindent=1em \isn{idv\_TI\_k\_B87}, p.~\pageref{st:idv-TI-k-B87}; \S\ref{sec:cmp-wfk}
\par\noindent\hangindent=1em \isn{idv\_TIbh\_B87}, p.~\pageref{st:idv-TIbh-B87}; \S\ref{sec:cmp-wfk}
\par\noindent\hangindent=1em \isn{idv\_true}, locale, assumption or constant; \S\ref{app:cmp-idv}
\par\noindent\hangindent=1em \isn{idv\_Tsh}, locale, assumption or constant; \S\ref{app:cmp-idv}
\par\noindent\hangindent=1em \isn{idv\_W}, p.~\pageref{st:idv-W}; \S\ref{sec:cmp-wfk}
\par\noindent\hangindent=1em \isn{idv\_W\_pl1}, p.~\pageref{st:idv-W-pl1}; \S\ref{app:cmp-idv}
\par\noindent\hangindent=1em \isn{idw\_ax}, p.~\pageref{st:idw-ax}; \S\ref{sec:cmp-term}
\par\noindent\hangindent=1em \isn{idw\_ax\_new\_ctrl}, p.~\pageref{st:idw-ax-new-ctrl}; \S\ref{app:cmp-idw}
\par\noindent\hangindent=1em \isn{idw\_ax\_Q}, p.~\pageref{st:idw-ax-Q}; \S\ref{app:cmp-idw}
\par\noindent\hangindent=1em \isn{idw\_cstage}, p.~\pageref{st:idw-cstage}; \S\ref{app:cmp-idw}
\par\noindent\hangindent=1em \isn{idw\_DescW\_def}, p.~\pageref{st:idw-DescW-def}; \S\ref{app:cmp-idw}
\par\noindent\hangindent=1em \isn{idw\_F4\_bound}, p.~\pageref{st:idw-F4-bound}; \S\ref{app:cmp-idw}
\par\noindent\hangindent=1em \isn{idw\_H\_dom}, p.~\pageref{st:idw-H-dom}; \S\ref{app:cmp-idw}
\par\noindent\hangindent=1em \isn{idw\_inst\_P2T}, p.~\pageref{st:idw-inst-P2T}; \S\ref{app:cmp-idw}
\par\noindent\hangindent=1em \isn{idw\_l414}, p.~\pageref{st:idw-l414}; \S\ref{app:cmp-idw}
\par\noindent\hangindent=1em \isn{idw\_l45}, p.~\pageref{st:idw-l45}; \S\ref{app:cmp-idw}
\par\noindent\hangindent=1em \isn{idw\_l46}, p.~\pageref{st:idw-l46}; \S\ref{app:cmp-idw}
\par\noindent\hangindent=1em \isn{idw\_l47}, p.~\pageref{st:idw-l47}; \S\ref{app:cmp-idw}
\par\noindent\hangindent=1em \isn{idw\_l48\_omega}, p.~\pageref{st:idw-l48-omega}; \S\ref{app:cmp-idw}
\par\noindent\hangindent=1em \isn{idw\_ND\_q\_iff}, p.~\pageref{st:idw-ND-q-iff}; \S\ref{sec:cmp-wfq}
\par\noindent\hangindent=1em \isn{idw\_NDS\_ctrl}, p.~\pageref{st:idw-NDS-ctrl}; \S\ref{app:cmp-idw}
\par\noindent\hangindent=1em \isn{idw\_not\_B87W}, p.~\pageref{st:idw-not-B87W}; \S\ref{sec:cmp-term}
\par\noindent\hangindent=1em \isn{idw\_not\_B87W\_idu}, p.~\pageref{st:idw-not-B87W-idu}; \S\ref{sec:cmp-term}
\par\noindent\hangindent=1em \isn{idw\_not\_descW}, p.~\pageref{st:idw-not-descW}; \S\ref{sec:cmp-wfq}
\par\noindent\hangindent=1em \isn{idw\_not\_descW\_idu}, p.~\pageref{st:idw-not-descW-idu}; \S\ref{sec:cmp-wfq}
\par\noindent\hangindent=1em \isn{idw\_not\_TI\_q}, p.~\pageref{st:idw-not-TI-q}; \S\ref{sec:cmp-wfq}
\par\noindent\hangindent=1em \isn{idw\_not\_TI\_q\_idu}, p.~\pageref{st:idw-not-TI-q-idu}; \S\ref{sec:cmp-wfq}
\par\noindent\hangindent=1em \isn{idw\_prop1w}, p.~\pageref{st:idw-prop1w}; \S\ref{app:cmp-idw}
\par\noindent\hangindent=1em \isn{idw\_prv}, locale, assumption or constant; \S\ref{sec:cmp-term}
\par\noindent\hangindent=1em \isn{idw\_prv\_consistent}, p.~\pageref{st:idw-prv-consistent}; \S\ref{sec:cmp-term}
\par\noindent\hangindent=1em \isn{idw\_prv\_ctrl}, p.~\pageref{st:idw-prv-ctrl}; \S\ref{sec:cmp-term}
\par\noindent\hangindent=1em \isn{idw\_prv\_of\_ax}, p.~\pageref{st:idw-prv-of-ax}; \S\ref{app:cmp-idw}
\par\noindent\hangindent=1em \isn{idw\_prv\_of\_idu}, p.~\pageref{st:idw-prv-of-idu}; \S\ref{sec:cmp-term}
\par\noindent\hangindent=1em \isn{idw\_prv\_of\_idv}, p.~\pageref{st:idw-prv-of-idv}; \S\ref{app:cmp-idw}
\par\noindent\hangindent=1em \isn{idw\_prv\_sent\_ctrl}, p.~\pageref{st:idw-prv-sent-ctrl}; \S\ref{sec:cmp-term}
\par\noindent\hangindent=1em \isn{idw\_Rq\_def}, p.~\pageref{st:idw-Rq-def}; \S\ref{sec:cmp-wfq}
\par\noindent\hangindent=1em \isn{idw\_Rq\_sgq}, p.~\pageref{st:idw-Rq-sgq}; \S\ref{sec:cmp-wfq}
\par\noindent\hangindent=1em \isn{idw\_shift}, p.~\pageref{st:idw-shift}; \S\ref{sec:cmp-term}
\par\noindent\hangindent=1em \isn{idw\_Sq\_def}, p.~\pageref{st:idw-Sq-def}; \S\ref{sec:cmp-wfq}
\par\noindent\hangindent=1em \isn{idw\_Sq\_val}, p.~\pageref{st:idw-Sq-val}; \S\ref{sec:cmp-wfq}
\par\noindent\hangindent=1em \isn{idw\_thm40}, p.~\pageref{st:idw-thm40}; \S\ref{sec:cmp-term}
\par\noindent\hangindent=1em \isn{idw\_thmW}, p.~\pageref{st:idw-thmW}; \S\ref{sec:cmp-wfq}
\par\noindent\hangindent=1em \isn{idw\_TI\_ctrl}, p.~\pageref{st:idw-TI-ctrl}; \S\ref{app:cmp-idw}
\par\noindent\hangindent=1em \isn{idw\_TI\_false}, p.~\pageref{st:idw-TI-false}; \S\ref{app:cmp-idw}
\par\noindent\hangindent=1em \isn{idw\_TI\_q\_sent}, p.~\pageref{st:idw-TI-q-sent}; \S\ref{app:cmp-idw}
\par\noindent\hangindent=1em \isn{idw\_Tsh\_bound}, p.~\pageref{st:idw-Tsh-bound}; \S\ref{app:cmp-idw}
\par\noindent\hangindent=1em \isn{g2\_syn.iPrcT\_dec}, p.~\pageref{st:iPrcT-dec}; App.~\ref{app:tr-conIGA}
\par\noindent\hangindent=1em \isn{g2\_syn.iPrcT\_transfer}, p.~\pageref{st:iPrcT-transfer}; App.~\ref{app:tr-conIGA}
\par\noindent\hangindent=1em \isn{g2\_syn.iPrcT\_transfer2}, p.~\pageref{st:iPrcT-transfer2}; App.~\ref{app:tr-conIGA}
\par\noindent\hangindent=1em \isn{kS.ir\_impI\_bool}, p.~\pageref{st:ir-impI-bool}; \S\ref{app:lvl-cnf}
\par\noindent\hangindent=1em \isn{itb\_not\_proof\_grounded}, p.~\pageref{st:itb-not-proof-grounded}; \S\ref{sec:intro}
\par\noindent\hangindent=1em \isn{rga.iWft\_closed}, p.~\pageref{st:iWft-closed}; App.~\ref{app:mech}
\par\noindent\hangindent=1em \isn{lvg0.lbm\_skelg}, p.~\pageref{st:lbm-skelg}; \S\ref{sec:lanecnf}
\par\noindent\hangindent=1em \isn{rga.lcd\_accLaw}, p.~\pageref{st:lcd-accLaw}; \S\ref{sec:lanecnf}, \S\ref{app:lvl-cnf}
\par\noindent\hangindent=1em \isn{rga.lcd\_Con0}, p.~\pageref{st:lcd-Con0}; \ref{thm:lanecnf}
\par\noindent\hangindent=1em \isn{rga.lcd\_consistent}, p.~\pageref{st:lcd-consistent}; \S\ref{sec:lanecnf}
\par\noindent\hangindent=1em \isn{rga.lcd\_consistent0}, p.~\pageref{st:lcd-consistent0}; \ref{prop:classset}, \S\ref{app:lvl-cnf}
\par\noindent\hangindent=1em \isn{rga.lcd\_faithful}, p.~\pageref{st:lcd-faithful}; \S\ref{sec:lanecnf}
\par\noindent\hangindent=1em \isn{rga.lcd\_fin\_lt\_om}, p.~\pageref{st:lcd-fin-lt-om}; \S\ref{sec:lanecnf}, \S\ref{app:lvl-cnf}
\par\noindent\hangindent=1em \isn{rga.lcd\_fin\_lt\_omR}, p.~\pageref{st:lcd-fin-lt-omR}; \S\ref{app:lvl-cnf}
\par\noindent\hangindent=1em \isn{rga.lcd\_fire\_om1}, p.~\pageref{st:lcd-fire-om1}; \S\ref{sec:lanecnf}
\par\noindent\hangindent=1em \isn{rga.lcd\_incl\_le}, p.~\pageref{st:lcd-incl-le}; \S\ref{sec:lanecnf}
\par\noindent\hangindent=1em \isn{rga.lcd\_incl\_om\_om1}, p.~\pageref{st:lcd-incl-om-om1}; \S\ref{sec:lanecnf}
\par\noindent\hangindent=1em \isn{rga.lcd\_ind}, p.~\pageref{st:lcd-ind}; \S\ref{sec:lanecnf}
\par\noindent\hangindent=1em \isn{rga.lcd\_lvg}, p.~\pageref{st:lcd-lvg}; \S\ref{sec:lanecnf}, \S\ref{app:lvl-cnf}
\par\noindent\hangindent=1em \isn{rga.lcd\_lvg0}, p.~\pageref{st:lcd-lvg0}; \S\ref{sec:lanecnf}
\par\noindent\hangindent=1em \isn{rga.lcd\_lvgb}, p.~\pageref{st:lcd-lvgb}; \S\ref{sec:lanecnf}, \S\ref{app:lvl-cnf}
\par\noindent\hangindent=1em \isn{rga.lcd\_not\_Con}, p.~\pageref{st:lcd-not-Con}; \ref{thm:lanecnf}
\par\noindent\hangindent=1em \isn{rga.lcd\_om\_lt\_om1}, p.~\pageref{st:lcd-om-lt-om1}; \S\ref{sec:lanecnf}
\par\noindent\hangindent=1em \isn{rga.lcd\_om\_lt\_om1R}, p.~\pageref{st:lcd-om-lt-om1R}; \S\ref{app:lvl-cnf}
\par\noindent\hangindent=1em \isn{rga.lcd\_om\_no\_bnd}, p.~\pageref{st:lcd-om-no-bnd}; \S\ref{sec:lanecnf}
\par\noindent\hangindent=1em \isn{rga.lcd\_proper\_om\_om1}, p.~\pageref{st:lcd-proper-om-om1}; \S\ref{sec:lanecnf}
\par\noindent\hangindent=1em \isn{rga.lcd\_proper\_om\_om1\_set}, p.~\pageref{st:lcd-proper-om-om1-set}; \S\ref{sec:lanecnf}
\par\noindent\hangindent=1em \isn{rga.lcd\_Sin}, p.~\pageref{st:lcd-Sin}; \ref{thm:open}
\par\noindent\hangindent=1em \isn{rga.lcd\_SinB\_B}, p.~\pageref{st:lcd-SinB-B}; \S\ref{sec:lanecnf}
\par\noindent\hangindent=1em \isn{rga.lcd\_Sout}, p.~\pageref{st:lcd-Sout}; \ref{thm:open}
\par\noindent\hangindent=1em \isn{rga.lcd\_SoutB\_B}, p.~\pageref{st:lcd-SoutB-B}; \S\ref{sec:lanecnf}
\par\noindent\hangindent=1em \isn{rga.lcd\_tab}, p.~\pageref{st:lcd-tab}; \S\ref{sec:lanecnf}
\par\noindent\hangindent=1em \isn{rga.lcd\_two\_noncode}, p.~\pageref{st:lcd-two-noncode}; \S\ref{sec:lanecnf}
\par\noindent\hangindent=1em \isn{rga.lcd\_two\_nothing\_below}, p.~\pageref{st:lcd-two-nothing-below}; \S\ref{sec:lanecnf}
\par\noindent\hangindent=1em \isn{lvg.lcl\_COg}, p.~\pageref{st:lcl-COg}; \S\ref{app:lvl-cnf}
\par\noindent\hangindent=1em \isn{lvg.lcl\_Con0g}, p.~\pageref{st:lcl-Con0g}; \S\ref{app:lvl-cnf}
\par\noindent\hangindent=1em \isn{rga.lcx\_cnf\_cross}, p.~\pageref{st:lcx-cnf-cross}; \ref{thm:lanecnf}
\par\noindent\hangindent=1em \isn{rga.lcx\_cnf\_cross\_not}, p.~\pageref{st:lcx-cnf-cross-not}; \ref{thm:lanecnf}
\par\noindent\hangindent=1em \isn{rga.lcx\_cnf\_NI}, p.~\pageref{st:lcx-cnf-NI}; \ref{thm:lanecnf}
\par\noindent\hangindent=1em \isn{lvg.lcx\_CO}, p.~\pageref{st:lcx-CO}; \S\ref{app:lvl-cnf}
\par\noindent\hangindent=1em \isn{lvg.lcx\_Con}, p.~\pageref{st:lcx-Con}; \S\ref{app:lvl-cnf}
\par\noindent\hangindent=1em \isn{lvg.lcx\_conj\_in}, p.~\pageref{st:lcx-conj-in}; \S\ref{app:lvl-cnf}
\par\noindent\hangindent=1em \isn{lvg.lcx\_cross}, p.~\pageref{st:lcx-cross}; \ref{thm:lanecnf}
\par\noindent\hangindent=1em \isn{rga.lcx\_cross\_iff}, p.~\pageref{st:lcx-cross-iff}; \ref{thm:lanecnf}
\par\noindent\hangindent=1em \isn{lvg0.lcx\_cross\_not}, p.~\pageref{st:lcx-cross-not}; \S\ref{app:lvl-cnf}
\par\noindent\hangindent=1em \isn{rga.lcx\_cross\_pair}, p.~\pageref{st:lcx-cross-pair}; \ref{thm:lanecnf}
\par\noindent\hangindent=1em \isn{rga.lcx\_cross\_pair\_faithful}, p.~\pageref{st:lcx-cross-pair-faithful}; \S\ref{sec:lanecnf}
\par\noindent\hangindent=1em \isn{rga.lcx\_cross\_pair\_fin\_om}, p.~\pageref{st:lcx-cross-pair-fin-om}; \S\ref{sec:lanecnf}
\par\noindent\hangindent=1em \isn{rga.lcx\_cross\_pair\_om\_om1}, p.~\pageref{st:lcx-cross-pair-om-om1}; \S\ref{sec:lanecnf}
\par\noindent\hangindent=1em \isn{lvg0.lcx\_IN}, p.~\pageref{st:lcx-IN}; \S\ref{app:lvl-cnf}
\par\noindent\hangindent=1em \isn{lvg0.lcx\_incl}, p.~\pageref{st:lcx-incl}; \S\ref{sec:lanecnf}, \ref{prop:classmem}
\par\noindent\hangindent=1em \isn{lvg0.lcx\_incl\_NI}, p.~\pageref{st:lcx-incl-NI}; \S\ref{app:lvl-cnf}
\par\noindent\hangindent=1em \isn{lvg.lcx\_X}, p.~\pageref{st:lcx-X}; \S\ref{app:lvl-cnf}
\par\noindent\hangindent=1em \isn{lvg0.lcz\_indg}, p.~\pageref{st:lcz-indg}; \S\ref{sec:lanecnf}
\par\noindent\hangindent=1em \isn{lvgb.lg\_B\_num}, p.~\pageref{st:lg-B-num}; \S\ref{app:lvl-cnf}
\par\noindent\hangindent=1em \isn{rga.lnp\_cnf\_dn}, p.~\pageref{st:lnp-cnf-dn}; \S\ref{app:lvl-cnf}
\par\noindent\hangindent=1em \isn{rga.lo4\_not\_Con0}, p.~\pageref{st:lo4-not-Con0}; \ref{thm:lane}
\par\noindent\hangindent=1em \isn{rga.lvbd\_not\_OK\_Suc}, p.~\pageref{st:lvbd-not-OK-Suc}; \ref{lem:admits}
\par\noindent\hangindent=1em \isn{rga.lvbd\_OK\_iff}, p.~\pageref{st:lvbd-OK-iff}; \ref{lem:admits}
\par\noindent\hangindent=1em \isn{rga.lvbd\_SinB\_0}, p.~\pageref{st:lvbd-SinB-0}; App.~\ref{app:lvl-top}
\par\noindent\hangindent=1em \isn{rga.lvbd\_SinB\_of\_S}, p.~\pageref{st:lvbd-SinB-of-S}; \ref{prop:openB}
\par\noindent\hangindent=1em \isn{rga.lvbd\_SoutB\_0}, p.~\pageref{st:lvbd-SoutB-0}; App.~\ref{app:lvl-top}
\par\noindent\hangindent=1em \isn{rga.lvbd\_SoutB\_of\_S}, p.~\pageref{st:lvbd-SoutB-of-S}; \ref{prop:openB}
\par\noindent\hangindent=1em \isn{lvg}, locale, assumption or constant; \S\ref{sec:lanecnf}
\par\noindent\hangindent=1em \isn{lvg0}, locale, assumption or constant; \S\ref{sec:lanecnf}
\par\noindent\hangindent=1em \isn{lvg0\_def}, p.~\pageref{st:lvg0-def}; \S\ref{sec:lanecnf}
\par\noindent\hangindent=1em \isn{rga.lvg0\_num}, p.~\pageref{st:lvg0-num}; \S\ref{sec:lanecnf}
\par\noindent\hangindent=1em \isn{lvg\_axioms\_def}, p.~\pageref{st:lvg-axioms-def}; \S\ref{sec:lanecnf}
\par\noindent\hangindent=1em \isn{lvg\_def}, p.~\pageref{st:lvg-def}; \S\ref{sec:lanecnf}
\par\noindent\hangindent=1em \isn{lvg0.lvg\_goedel2}, p.~\pageref{st:lvg-goedel2}; \S\ref{app:lvl-cnf}
\par\noindent\hangindent=1em \isn{lvg0.lvg\_hostK}, p.~\pageref{st:lvg-hostK}; \S\ref{app:lvl-cnf}
\par\noindent\hangindent=1em \isn{lvg0.lvg\_incl\_le}, p.~\pageref{st:lvg-incl-le}; \S\ref{app:lvl-cnf}
\par\noindent\hangindent=1em \isn{rga.lvg\_num}, p.~\pageref{st:lvg-num}; \S\ref{sec:lanecnf}
\par\noindent\hangindent=1em \isn{lvg0.lvg\_OK\_kit}, p.~\pageref{st:lvg-OK-kit}; \S\ref{app:lvl-cnf}
\par\noindent\hangindent=1em \isn{lvg.lvg\_step\_cond}, p.~\pageref{st:lvg-step-cond}; \S\ref{app:lvl-cnf}
\par\noindent\hangindent=1em \isn{rga.lvgAccLaw\_def}, p.~\pageref{st:lvgAccLaw-def}; \S\ref{sec:lanecnf}
\par\noindent\hangindent=1em \isn{rga.lvgAccLaw\_num}, p.~\pageref{st:lvgAccLaw-num}; \S\ref{sec:lanecnf}
\par\noindent\hangindent=1em \isn{rga.lvgAnte\_def}, p.~\pageref{st:lvgAnte-def}; \ref{prop:classmem}
\par\noindent\hangindent=1em \isn{lvgb}, locale, assumption or constant; \S\ref{sec:lanecnf}
\par\noindent\hangindent=1em \isn{lvgb\_axioms\_def}, p.~\pageref{st:lvgb-axioms-def}; \S\ref{sec:lanecnf}
\par\noindent\hangindent=1em \isn{lvgb\_def}, p.~\pageref{st:lvgb-def}; \S\ref{sec:lanecnf}
\par\noindent\hangindent=1em \isn{rga.lvgB\_def}, p.~\pageref{st:lvgB-def}; \S\ref{sec:lanecnf}
\par\noindent\hangindent=1em \isn{rga.lvgb\_num}, p.~\pageref{st:lvgb-num}; \S\ref{sec:lanecnf}
\par\noindent\hangindent=1em \isn{rga.lvgCon\_def}, p.~\pageref{st:lvgCon-def}; \S\ref{sec:lanecnf}
\par\noindent\hangindent=1em \isn{lvg0.lvgOK\_B}, p.~\pageref{st:lvgOK-B}; \S\ref{app:lvl-cnf}
\par\noindent\hangindent=1em \isn{rga.lvgOK\_def}, p.~\pageref{st:lvgOK-def}; \S\ref{sec:lanecnf}
\par\noindent\hangindent=1em \isn{rga.lvn\_closed}, p.~\pageref{st:lvn-closed}; App.~\ref{app:lvl-top}
\par\noindent\hangindent=1em \isn{rga.lvn\_consistent}, p.~\pageref{st:lvn-consistent}; \ref{lem:lvn}
\par\noindent\hangindent=1em \isn{rga.lvn\_cross}, p.~\pageref{st:lvn-cross}; \ref{thm:lane}
\par\noindent\hangindent=1em \isn{rga.lvn\_cross\_iff}, p.~\pageref{st:lvn-cross-iff}; \ref{thm:lane}
\par\noindent\hangindent=1em \isn{rga.lvn\_cross\_not}, p.~\pageref{st:lvn-cross-not}; \ref{thm:lane}
\par\noindent\hangindent=1em \isn{rga.lvn\_cross\_pair}, p.~\pageref{st:lvn-cross-pair}; \ref{thm:lane}
\par\noindent\hangindent=1em \isn{rga.lvn\_faithful}, p.~\pageref{st:lvn-faithful}; \ref{lem:lvn}
\par\noindent\hangindent=1em \isn{rga.lvn\_genuine}, p.~\pageref{st:lvn-genuine}; App.~\ref{app:lvl-top}
\par\noindent\hangindent=1em \isn{rga.lvn\_goedel2}, p.~\pageref{st:lvn-goedel2}; \ref{thm:lane}
\par\noindent\hangindent=1em \isn{sri\_tab\_re.lvn\_goedel2\_hostB}, p.~\pageref{st:lvn-goedel2-hostB}; App.~\ref{app:lvl-top}
\par\noindent\hangindent=1em \isn{sri\_tab\_re.lvn\_hostLGB\_fires\_iff}, p.~\pageref{st:lvn-hostLGB-fires-iff}; App.~\ref{app:lvl-top}
\par\noindent\hangindent=1em \isn{rga.lvn\_hostv}, p.~\pageref{st:lvn-hostv}; App.~\ref{app:lvl-top}
\par\noindent\hangindent=1em \isn{rga.lvn\_IN}, p.~\pageref{st:lvn-IN}; App.~\ref{app:lvl-top}
\par\noindent\hangindent=1em \isn{rga.lvn\_incl\_le}, p.~\pageref{st:lvn-incl-le}; \ref{thm:lane}
\par\noindent\hangindent=1em \isn{rga.lvn\_incl\_tab}, p.~\pageref{st:lvn-incl-tab}; App.~\ref{app:lvl-top}
\par\noindent\hangindent=1em \isn{rga.lvn\_incl\_unres}, p.~\pageref{st:lvn-incl-unres}; \ref{thm:lane}
\par\noindent\hangindent=1em \isn{rga.lvn\_L0}, p.~\pageref{st:lvn-L0}; \ref{lem:admits}
\par\noindent\hangindent=1em \isn{rga.lvn\_step\_cond}, p.~\pageref{st:lvn-step-cond}; App.~\ref{app:lvl-top}
\par\noindent\hangindent=1em \isn{rga.lvn\_step\_condCO}, p.~\pageref{st:lvn-step-condCO}; App.~\ref{app:lvl-top}
\par\noindent\hangindent=1em \isn{rga.lvn\_tab}, p.~\pageref{st:lvn-tab}; \S\ref{sec:level}, \ref{thm:lane}
\par\noindent\hangindent=1em \isn{rga.lvn\_TO\_num}, p.~\pageref{st:lvn-TO-num}; App.~\ref{app:lvl-top}
\par\noindent\hangindent=1em \isn{rga.lvn\_wft}, not printed; App.~\ref{app:lvl-top}
\par\noindent\hangindent=1em \isn{rga.lvnAnte\_def}, p.~\pageref{st:lvnAnte-def}; \S\ref{sec:level}
\par\noindent\hangindent=1em \isn{rga.lvnAr\_def}, p.~\pageref{st:lvnAr-def}; \S\ref{sec:level}
\par\noindent\hangindent=1em \isn{rga.lvnB\_def}, p.~\pageref{st:lvnB-def}; \S\ref{sec:level}
\par\noindent\hangindent=1em \isn{rga.lvnCon\_def}, p.~\pageref{st:lvnCon-def}; \S\ref{sec:level}
\par\noindent\hangindent=1em \isn{rga.lvnCon\_lvg}, p.~\pageref{st:lvnCon-lvg}; \S\ref{sec:lanecnf}
\par\noindent\hangindent=1em \isn{rga.lvnG\_def}, p.~\pageref{st:lvnG-def}; \S\ref{sec:level}
\par\noindent\hangindent=1em \isn{rga.lvnKH\_def}, p.~\pageref{st:lvnKH-def}; \S\ref{sec:level}
\par\noindent\hangindent=1em \isn{rga.lvnKU\_def}, p.~\pageref{st:lvnKU-def}; \S\ref{sec:level}
\par\noindent\hangindent=1em \isn{rga.lvnL\_def}, p.~\pageref{st:lvnL-def}; \S\ref{sec:level}
\par\noindent\hangindent=1em \isn{rga.lvnL\_lvg}, p.~\pageref{st:lvnL-lvg}; \S\ref{sec:lanecnf}
\par\noindent\hangindent=1em \isn{rga.lvnLv\_def}, p.~\pageref{st:lvnLv-def}; \S\ref{sec:level}
\par\noindent\hangindent=1em \isn{rga.lvnOK\_B}, p.~\pageref{st:lvnOK-B}; \ref{lem:admits}
\par\noindent\hangindent=1em \isn{rga.lvnOK\_def}, p.~\pageref{st:lvnOK-def}; \ref{lem:admits}
\par\noindent\hangindent=1em \isn{rga.lvnOK\_empty}, p.~\pageref{st:lvnOK-empty}; \ref{lem:admits}
\par\noindent\hangindent=1em \isn{rga.lvnOK\_le}, p.~\pageref{st:lvnOK-le}; App.~\ref{app:lvl-top}
\par\noindent\hangindent=1em \isn{rga.lvnTO\_def}, p.~\pageref{st:lvnTO-def}; \S\ref{sec:level}
\par\noindent\hangindent=1em \isn{lvg0.lvo\_trc0g}, p.~\pageref{st:lvo-trc0g}; \S\ref{app:lvl-cnf}
\par\noindent\hangindent=1em \isn{lvg0.lvo\_trcG0g}, p.~\pageref{st:lvo-trcG0g}; \S\ref{app:lvl-cnf}
\par\noindent\hangindent=1em \isn{lvg0.lvo\_Ttg}, p.~\pageref{st:lvo-Ttg}; \S\ref{app:lvl-cnf}
\par\noindent\hangindent=1em \isn{rga.lvp\_CO}, p.~\pageref{st:lvp-CO}; App.~\ref{app:lvl-top}
\par\noindent\hangindent=1em \isn{rga.lvp\_Con}, p.~\pageref{st:lvp-Con}; \ref{lem:admits}
\par\noindent\hangindent=1em \isn{rga.lvp\_Con0}, p.~\pageref{st:lvp-Con0}; \ref{thm:lane}
\par\noindent\hangindent=1em \isn{rga.lvp\_lvl}, p.~\pageref{st:lvp-lvl}; App.~\ref{app:lvl-top}
\par\noindent\hangindent=1em \isn{rga.lvp\_pair}, p.~\pageref{st:lvp-pair}; \ref{thm:lane}
\par\noindent\hangindent=1em \isn{lvg0.lvp\_RIiOg}, p.~\pageref{st:lvp-RIiOg}; \S\ref{app:lvl-cnf}
\par\noindent\hangindent=1em \isn{lvg.lvp\_RIoAg}, p.~\pageref{st:lvp-RIoAg}; \S\ref{app:lvl-cnf}
\par\noindent\hangindent=1em \isn{rga.lvpCT\_def}, p.~\pageref{st:lvpCT-def}; \S\ref{sec:level}
\par\noindent\hangindent=1em \isn{rga.lvw\_FI\_def}, p.~\pageref{st:lvw-FI-def}; \ref{thm:open}
\par\noindent\hangindent=1em \isn{rga.lvw\_FO\_def}, p.~\pageref{st:lvw-FO-def}; \ref{thm:open}
\par\noindent\hangindent=1em \isn{rga.lvw\_GP\_def}, p.~\pageref{st:lvw-GP-def}; \ref{thm:open}
\par\noindent\hangindent=1em \isn{rga.lvw\_S\_of\_skel}, p.~\pageref{st:lvw-S-of-skel}; App.~\ref{app:lvl-top}
\par\noindent\hangindent=1em \isn{rga.lvw\_S\_of\_skel0}, p.~\pageref{st:lvw-S-of-skel0}; App.~\ref{app:lvl-top}
\par\noindent\hangindent=1em \isn{rga.lvw\_Sin}, p.~\pageref{st:lvw-Sin}; \ref{thm:open}
\par\noindent\hangindent=1em \isn{rga.lvw\_SinB}, p.~\pageref{st:lvw-SinB}; \ref{prop:openB}
\par\noindent\hangindent=1em \isn{rga.lvw\_SinB\_B}, p.~\pageref{st:lvw-SinB-B}; \ref{prop:openB}
\par\noindent\hangindent=1em \isn{rga.lvw\_SinBS\_def}, p.~\pageref{st:lvw-SinBS-def}; \ref{prop:openB}
\par\noindent\hangindent=1em \isn{lvg.lvw\_Sing}, p.~\pageref{st:lvw-Sing}; \S\ref{app:lvl-cnf}
\par\noindent\hangindent=1em \isn{rga.lvw\_SinS\_def}, p.~\pageref{st:lvw-SinS-def}; \ref{thm:open}
\par\noindent\hangindent=1em \isn{rga.lvw\_skel}, p.~\pageref{st:lvw-skel}; App.~\ref{app:lvl-top}
\par\noindent\hangindent=1em \isn{rga.lvw\_Sout}, p.~\pageref{st:lvw-Sout}; \ref{thm:open}
\par\noindent\hangindent=1em \isn{rga.lvw\_SoutB}, p.~\pageref{st:lvw-SoutB}; \ref{prop:openB}
\par\noindent\hangindent=1em \isn{rga.lvw\_SoutB\_B}, p.~\pageref{st:lvw-SoutB-B}; \ref{prop:openB}
\par\noindent\hangindent=1em \isn{rga.lvw\_SoutBS\_def}, p.~\pageref{st:lvw-SoutBS-def}; \ref{prop:openB}
\par\noindent\hangindent=1em \isn{lvg.lvw\_Soutg}, p.~\pageref{st:lvw-Soutg}; \S\ref{app:lvl-cnf}
\par\noindent\hangindent=1em \isn{rga.lvw\_SoutS\_def}, p.~\pageref{st:lvw-SoutS-def}; \ref{thm:open}
\par\noindent\hangindent=1em \isn{rga.lvw\_Step}, p.~\pageref{st:lvw-Step}; App.~\ref{app:lvl-top}
\par\noindent\hangindent=1em \isn{rga.lvw\_TIN}, p.~\pageref{st:lvw-TIN}; App.~\ref{app:lvl-top}
\par\noindent\hangindent=1em \isn{rga.lvw\_TIN\_lv}, p.~\pageref{st:lvw-TIN-lv}; App.~\ref{app:lvl-top}
\par\noindent\hangindent=1em \isn{rga.lvw\_TOUT}, p.~\pageref{st:lvw-TOUT}; App.~\ref{app:lvl-top}
\par\noindent\hangindent=1em \isn{rga.lvw\_TOUT\_lv}, p.~\pageref{st:lvw-TOUT-lv}; App.~\ref{app:lvl-top}
\par\noindent\hangindent=1em \isn{rga.n2pr\_sc\_good}, p.~\pageref{st:n2pr-sc-good}; \ref{thm:ctable}
\par\noindent\hangindent=1em \isn{g2\_ent.not\_goedelGT\_not\_con\_ent}, p.~\pageref{st:not-goedelGT-not-con-ent}; App.~\ref{app:tr-conIGA}
\par\noindent\hangindent=1em \isn{rga.omvS\_all\_inst}, p.~\pageref{st:omvS-all-inst}; App.~\ref{app:veb}
\par\noindent\hangindent=1em \isn{rga.omvS\_guard\_or}, p.~\pageref{st:omvS-guard-or}; App.~\ref{app:veb}
\par\noindent\hangindent=1em \isn{rga.oOCKB\_def}, p.~\pageref{st:oOCKB-def}; \ref{prop:bh1}
\par\noindent\hangindent=1em \isn{rga.oOp\_bh\_bridge}, p.~\pageref{st:oOp-bh-bridge}; \S\ref{sec:cmp-wfk}, App.~\ref{app:cmp-top}
\par\noindent\hangindent=1em \isn{ot\_rd\_iso}, p.~\pageref{st:ot-rd-iso}; \S\ref{sec:cmp-wfk}
\par\noindent\hangindent=1em \isn{ot\_T}, locale, assumption or constant; \S\ref{app:cmp-id1}
\par\noindent\hangindent=1em \isn{ot\_wf\_cnt}, p.~\pageref{st:ot-wf-cnt}; \S\ref{app:cmp-bound}
\par\noindent\hangindent=1em \isn{otq\_wf\_cnt}, p.~\pageref{st:otq-wf-cnt}; \ref{thm:four}(4), \S\ref{sec:cmp-how}, \S\ref{sec:cmp-wfq}, \S\ref{app:cmp-bound}
\par\noindent\hangindent=1em \isn{otw\_bridge\_k}, p.~\pageref{st:otw-bridge-k}; \S\ref{sec:cmp-wfk}
\par\noindent\hangindent=1em \isn{otw\_bridge\_omega}, p.~\pageref{st:otw-bridge-omega}; \S\ref{sec:cmp-wfw}
\par\noindent\hangindent=1em \isn{otw\_cnk}, locale, assumption or constant; \S\ref{app:cmp-bound}
\par\noindent\hangindent=1em \isn{otw\_emb}, locale, assumption or constant; \S\ref{app:cmp-bound}
\par\noindent\hangindent=1em \isn{rga.otw\_row\_omega}, p.~\pageref{st:otw-row-omega}; \S\ref{sec:cmp-wfw}
\par\noindent\hangindent=1em \isn{rga.otw\_row\_otk}, p.~\pageref{st:otw-row-otk}; \S\ref{sec:cmp-wfk}
\par\noindent\hangindent=1em \isn{otw\_seg\_cnk}, p.~\pageref{st:otw-seg-cnk}; \S\ref{sec:cmp-wfk}
\par\noindent\hangindent=1em \isn{rga.pa\_ChkPAr\_complete}, p.~\pageref{st:pa-ChkPAr-complete}; \S\ref{sec:intro}
\par\noindent\hangindent=1em \isn{rga.pr2fi\_oEmbQ\_code}, p.~\pageref{st:pr2fi-oEmbQ-code}; \S\ref{app:cmp-bound}
\par\noindent\hangindent=1em \isn{rga.pr2fi\_oSeq}, p.~\pageref{st:pr2fi-oSeq}; \S\ref{app:cmp-bound}
\par\noindent\hangindent=1em \isn{rga.pr2fi\_oSeqU\_eq}, p.~\pageref{st:pr2fi-oSeqU-eq}; \S\ref{app:cmp-bound}
\par\noindent\hangindent=1em \isn{rga.pr2fi\_sgcLtIdx}, p.~\pageref{st:pr2fi-sgcLtIdx}; \S\ref{sec:cmp-wfk}
\par\noindent\hangindent=1em \isn{rga.pr2fi\_sgcLtUIdx}, p.~\pageref{st:pr2fi-sgcLtUIdx}; \S\ref{sec:cmp-wfw}
\par\noindent\hangindent=1em \isn{sri\_host.rko\_riT}, p.~\pageref{st:rko-riT}; \S\ref{sec:eval}
\par\noindent\hangindent=1em \isn{rga.rku\_ante\_def}, p.~\pageref{st:rku-ante-def}; \ref{thm:four}(2)
\par\noindent\hangindent=1em \isn{rga.rku\_ar\_def}, p.~\pageref{st:rku-ar-def}; \ref{thm:four}(2)
\par\noindent\hangindent=1em \isn{rga.rku\_E\_def}, p.~\pageref{st:rku-E-def}; \ref{thm:four}(2)
\par\noindent\hangindent=1em \isn{rga.rku\_lv\_def}, p.~\pageref{st:rku-lv-def}; \ref{thm:four}(2)
\par\noindent\hangindent=1em \isn{rga.rku\_T\_def}, p.~\pageref{st:rku-T-def}; \ref{thm:four}(2)
\par\noindent\hangindent=1em \isn{rga.sc\_A0\_def}, p.~\pageref{st:sc-A0-def}; \ref{thm:ctable}
\par\noindent\hangindent=1em \isn{sgf\_host.sc\_acc\_num}, p.~\pageref{st:sc-acc-num}; App.~\ref{app:lvl-top}
\par\noindent\hangindent=1em \isn{rga.sc\_ante\_closed}, p.~\pageref{st:sc-ante-closed}; App.~\ref{app:ct-top}
\par\noindent\hangindent=1em \isn{rga.sc\_ante\_def}, p.~\pageref{st:sc-ante-def}; \ref{thm:ctable}
\par\noindent\hangindent=1em \isn{rga.sc\_ar\_def}, p.~\pageref{st:sc-ar-def}; \ref{thm:ctable}
\par\noindent\hangindent=1em \isn{rga.sc\_assign\_ext\_wft}, p.~\pageref{st:sc-assign-ext-wft}; App.~\ref{app:ct-top}
\par\noindent\hangindent=1em \isn{rga.sc\_assign\_id}, p.~\pageref{st:sc-assign-id}; App.~\ref{app:ct-top}
\par\noindent\hangindent=1em \isn{rga.sc\_consistent}, p.~\pageref{st:sc-consistent}; \ref{thm:ctable}
\par\noindent\hangindent=1em \isn{rga.sc\_contains\_univ\_wft}, p.~\pageref{st:sc-contains-univ-wft}; App.~\ref{app:ct-top}
\par\noindent\hangindent=1em \isn{rga.sc\_E\_def}, p.~\pageref{st:sc-E-def}; \ref{thm:ctable}
\par\noindent\hangindent=1em \isn{rga.sc\_extension}, p.~\pageref{st:sc-extension}; \ref{thm:ctable}
\par\noindent\hangindent=1em \isn{rga.sc\_good\_iff}, p.~\pageref{st:sc-good-iff}; App.~\ref{app:ct-top}
\par\noindent\hangindent=1em \isn{rga.sc\_mention\_lt}, p.~\pageref{st:sc-mention-lt}; App.~\ref{app:ct-top}
\par\noindent\hangindent=1em \isn{rga.sc\_P0\_def}, p.~\pageref{st:sc-P0-def}; \ref{thm:ctable}
\par\noindent\hangindent=1em \isn{rga.sc\_rk\_def}, p.~\pageref{st:sc-rk-def}; \ref{thm:ctable}
\par\noindent\hangindent=1em \isn{rga.sc\_sound}, p.~\pageref{st:sc-sound}; \ref{thm:ctable}
\par\noindent\hangindent=1em \isn{rga.sc\_tab}, p.~\pageref{st:sc-tab}; \ref{thm:ctable}
\par\noindent\hangindent=1em \isn{rga.sc\_u\_mor}, p.~\pageref{st:sc-u-mor}; App.~\ref{app:ct-top}
\par\noindent\hangindent=1em \isn{rga.sca\_ante\_def}, p.~\pageref{st:sca-ante-def}; \ref{thm:controls}
\par\noindent\hangindent=1em \isn{rga.sca\_aux\_bot}, p.~\pageref{st:sca-aux-bot}; \ref{thm:controls}
\par\noindent\hangindent=1em \isn{rga.sca\_aux\_host}, p.~\pageref{st:sca-aux-host}; App.~\ref{app:pf-ctl}
\par\noindent\hangindent=1em \isn{rga.sca\_aux\_not\_ordv}, p.~\pageref{st:sca-aux-not-ordv}; \ref{thm:controls}
\par\noindent\hangindent=1em \isn{rga.sca\_aux\_tab}, p.~\pageref{st:sca-aux-tab}; \ref{thm:controls}
\par\noindent\hangindent=1em \isn{rga.sca\_B\_def}, p.~\pageref{st:sca-B-def}; \ref{thm:controls}
\par\noindent\hangindent=1em \isn{rga.sca\_body\_def}, p.~\pageref{st:sca-body-def}; \ref{thm:controls}
\par\noindent\hangindent=1em \isn{rga.sca\_gd}, p.~\pageref{st:sca-gd}; \ref{thm:controls}
\par\noindent\hangindent=1em \isn{sri\_host0.sca\_host\_bot}, p.~\pageref{st:sca-host-bot}; App.~\ref{app:pf-ctl}
\par\noindent\hangindent=1em \isn{rga.sca\_host\_yablo}, p.~\pageref{st:sca-host-yablo}; App.~\ref{app:pf-ctl}
\par\noindent\hangindent=1em \isn{sca\_lt\_def}, p.~\pageref{st:sca-lt-def}; \ref{thm:controls}
\par\noindent\hangindent=1em \isn{rga.sca\_not\_acc}, p.~\pageref{st:sca-not-acc}; \ref{thm:controls}
\par\noindent\hangindent=1em \isn{rga.sca\_not\_tab}, p.~\pageref{st:sca-not-tab}; \ref{thm:controls}
\par\noindent\hangindent=1em \isn{rga.sca\_not\_tab\_sound}, p.~\pageref{st:sca-not-tab-sound}; \ref{thm:controls}
\par\noindent\hangindent=1em \isn{sca\_not\_wf}, p.~\pageref{st:sca-not-wf}; \ref{thm:controls}
\par\noindent\hangindent=1em \isn{rga.sca\_ordv}, p.~\pageref{st:sca-ordv}; \ref{thm:controls}
\par\noindent\hangindent=1em \isn{rga.sca\_other\_conds}, p.~\pageref{st:sca-other-conds}; \ref{thm:controls}
\par\noindent\hangindent=1em \isn{rga.sca\_Q\_def}, p.~\pageref{st:sca-Q-def}; \ref{thm:controls}
\par\noindent\hangindent=1em \isn{rga.sca\_Q\_wosr}, p.~\pageref{st:sca-Q-wosr}; App.~\ref{app:pf-ctl}
\par\noindent\hangindent=1em \isn{rga.sca\_R1}, p.~\pageref{st:sca-R1}; App.~\ref{app:pf-ctl}
\par\noindent\hangindent=1em \isn{sri\_host.sca\_R1\_host}, p.~\pageref{st:sca-R1-host}; App.~\ref{app:pf-ctl}
\par\noindent\hangindent=1em \isn{rga.sca\_R2}, p.~\pageref{st:sca-R2}; App.~\ref{app:pf-ctl}
\par\noindent\hangindent=1em \isn{sri\_host.sca\_R2\_host}, p.~\pageref{st:sca-R2-host}; App.~\ref{app:pf-ctl}
\par\noindent\hangindent=1em \isn{rga.sca\_tab\_iff\_wf}, p.~\pageref{st:sca-tab-iff-wf}; \ref{thm:controls}
\par\noindent\hangindent=1em \isn{rga.sca\_yablo}, p.~\pageref{st:sca-yablo}; \ref{thm:controls}
\par\noindent\hangindent=1em \isn{sri\_host0.sca\_Ypos}, p.~\pageref{st:sca-Ypos}; App.~\ref{app:pf-ctl}
\par\noindent\hangindent=1em \isn{rga.scc\_ConIGA}, p.~\pageref{st:scc-ConIGA}; \ref{thm:cderive}
\par\noindent\hangindent=1em \isn{rga.scc\_separation}, p.~\pageref{st:scc-separation}; \ref{thm:cderive}
\par\noindent\hangindent=1em \isn{rga.scl\_B87\_uni}, p.~\pageref{st:scl-B87-uni}; \S\ref{sec:cmp-term}
\par\noindent\hangindent=1em \isn{scl\_ex.scl\_ex\_sgl\_ex}, p.~\pageref{st:scl-ex-sgl-ex}; App.~\ref{app:ct-top}
\par\noindent\hangindent=1em \isn{scl\_fin.scl\_fin\_sgl\_fin}, p.~\pageref{st:scl-fin-sgl-fin}; App.~\ref{app:ct-top}
\par\noindent\hangindent=1em \isn{rga.scl\_WF\_bh}, p.~\pageref{st:scl-WF-bh}; \ref{thm:cderive}
\par\noindent\hangindent=1em \isn{rga.scl\_WF\_gamma0}, p.~\pageref{st:scl-WF-gamma0}; \ref{thm:cderive}
\par\noindent\hangindent=1em \isn{rga.scl\_WF\_omega\_P0}, p.~\pageref{st:scl-WF-omega-P0}; \ref{thm:cderive}
\par\noindent\hangindent=1em \isn{rga.scl\_WF\_omega\_tab}, p.~\pageref{st:scl-WF-omega-tab}; App.~\ref{app:ct-top}
\par\noindent\hangindent=1em \isn{rga.scl\_WF\_otk}, p.~\pageref{st:scl-WF-otk}; \ref{thm:cderive}
\par\noindent\hangindent=1em \isn{rga.scq\_acc\_all}, p.~\pageref{st:scq-acc-all}; \ref{thm:cderive}
\par\noindent\hangindent=1em \isn{rga.scq\_WF\_omega}, p.~\pageref{st:scq-WF-omega}; App.~\ref{app:ct-top}
\par\noindent\hangindent=1em \isn{rga.scs\_ante\_def}, p.~\pageref{st:scs-ante-def}; \ref{prop:strict}
\par\noindent\hangindent=1em \isn{rga.scs\_C\_not\_derivable}, p.~\pageref{st:scs-C-not-derivable}; \ref{prop:strict}
\par\noindent\hangindent=1em \isn{rga.scs\_conditional}, p.~\pageref{st:scs-conditional}; \ref{prop:strict}
\par\noindent\hangindent=1em \isn{rga.scs\_consistent}, p.~\pageref{st:scs-consistent}; \ref{prop:strict}
\par\noindent\hangindent=1em \isn{rga.scs\_curry}, p.~\pageref{st:scs-curry}; \ref{prop:strict}
\par\noindent\hangindent=1em \isn{rga.scs\_derives\_def}, p.~\pageref{st:scs-derives-def}; \ref{prop:strict}
\par\noindent\hangindent=1em \isn{rga.scs\_host}, p.~\pageref{st:scs-host}; \ref{prop:strict}
\par\noindent\hangindent=1em \isn{rga.scs\_sound}, p.~\pageref{st:scs-sound}; \ref{prop:strict}
\par\noindent\hangindent=1em \isn{rga.scs\_strict\_consistent}, p.~\pageref{st:scs-strict-consistent}; \ref{prop:strict}
\par\noindent\hangindent=1em \isn{rga.scs\_tab}, p.~\pageref{st:scs-tab}; \ref{prop:strict}, \ref{prop:slotgram}
\par\noindent\hangindent=1em \isn{rga.scs\_Y\_not\_N}, p.~\pageref{st:scs-Y-not-N}; \ref{prop:strict}
\par\noindent\hangindent=1em \isn{rga.sct\_ante\_def}, p.~\pageref{st:sct-ante-def}; \ref{thm:controls}
\par\noindent\hangindent=1em \isn{rga.sct\_derives\_def}, p.~\pageref{st:sct-derives-def}; \ref{thm:controls}
\par\noindent\hangindent=1em \isn{rga.sct\_gd\_curry}, p.~\pageref{st:sct-gd-curry}; \ref{thm:controls}
\par\noindent\hangindent=1em \isn{rga.sct\_host\_curry}, p.~\pageref{st:sct-host-curry}; App.~\ref{app:pf-ctl}
\par\noindent\hangindent=1em \isn{rga.sct\_not\_gd}, p.~\pageref{st:sct-not-gd}; \ref{def:table}, \ref{thm:controls}
\par\noindent\hangindent=1em \isn{rga.sct\_not\_tab}, p.~\pageref{st:sct-not-tab}; \ref{thm:controls}
\par\noindent\hangindent=1em \isn{rga.sct\_other\_conds}, p.~\pageref{st:sct-other-conds}; \ref{thm:controls}
\par\noindent\hangindent=1em \isn{sri\_host.sct\_rows\_eq}, p.~\pageref{st:sct-rows-eq+1}; \ref{thm:controls}
\par\noindent\hangindent=1em \isn{gcalc\_accbiv.sdq\_acc\_B}, p.~\pageref{st:sdq-acc-B}; App.~\ref{app:dec}
\par\noindent\hangindent=1em \isn{rga.sdq\_c3\_decW}, p.~\pageref{st:sdq-c3-decW}; App.~\ref{app:dec}
\par\noindent\hangindent=1em \isn{rga.sdq\_T1\_decW}, p.~\pageref{st:sdq-T1-decW}; App.~\ref{app:dec}
\par\noindent\hangindent=1em \isn{sds\_host.sds\_derives\_def}, p.~\pageref{st:sds-derives-def}; \ref{thm:saturated}
\par\noindent\hangindent=1em \isn{sds\_host.sds\_derivesR\_def}, p.~\pageref{st:sds-derivesR-def}; \ref{thm:saturated}
\par\noindent\hangindent=1em \isn{sds\_host.sds\_entR\_gcalc\_gfix}, p.~\pageref{st:sds-entR-gcalc-gfix}; App.~\ref{app:dec}
\par\noindent\hangindent=1em \isn{sds\_host.sds\_full\_list}, p.~\pageref{st:sds-full-list}; App.~\ref{app:dec}
\par\noindent\hangindent=1em \isn{sds\_host.sds\_full\_split}, p.~\pageref{st:sds-full-split}; App.~\ref{app:dec}
\par\noindent\hangindent=1em \isn{rga.sds\_iga\_eq}, p.~\pageref{st:sds-iga-eq}; \ref{thm:saturated}
\par\noindent\hangindent=1em \isn{sds\_host.sds\_iga\_incl}, p.~\pageref{st:sds-iga-incl}; App.~\ref{app:dec}
\par\noindent\hangindent=1em \isn{sds\_host.sds\_into}, p.~\pageref{st:sds-into}; App.~\ref{app:dec}
\par\noindent\hangindent=1em \isn{sds\_host.sds\_langW}, p.~\pageref{st:sds-langW}; App.~\ref{app:dec}
\par\noindent\hangindent=1em \isn{rga.sds\_localize}, p.~\pageref{st:sds-localize}; \ref{thm:saturated}
\par\noindent\hangindent=1em \isn{sds\_host.sds\_localizeW}, p.~\pageref{st:sds-localizeW}; App.~\ref{app:dec}
\par\noindent\hangindent=1em \isn{sds\_N}, p.~\pageref{st:sds-N}; \ref{thm:saturated}
\par\noindent\hangindent=1em \isn{sds\_pex.sds\_pex\_ctl}, p.~\pageref{st:sds-pex-ctl}; App.~\ref{app:dec}
\par\noindent\hangindent=1em \isn{rga.sds\_pred\_body}, p.~\pageref{st:sds-pred-body}; \S\ref{sec:gfix}, \ref{thm:saturated}
\par\noindent\hangindent=1em \isn{rga.sds\_pred\_ctl}, p.~\pageref{st:sds-pred-ctl}; \ref{thm:saturated}
\par\noindent\hangindent=1em \isn{rga.sds\_pred\_decided\_iga}, p.~\pageref{st:sds-pred-decided-iga}; \ref{def:decides}, \ref{thm:saturated}
\par\noindent\hangindent=1em \isn{rga.sds\_pred\_iga\_eq}, p.~\pageref{st:sds-pred-iga-eq}; \ref{thm:saturated}
\par\noindent\hangindent=1em \isn{rga.sds\_pred\_iga\_eqRW}, p.~\pageref{st:sds-pred-iga-eqRW}; \ref{thm:decided}
\par\noindent\hangindent=1em \isn{rga.sds\_pred\_localize}, p.~\pageref{st:sds-pred-localize}; App.~\ref{app:dec}
\par\noindent\hangindent=1em \isn{rga.sds\_pred\_tab}, p.~\pageref{st:sds-pred-tab}; \ref{def:decides}, \ref{thm:saturated}
\par\noindent\hangindent=1em \isn{rga.sds\_sat\_iga}, p.~\pageref{st:sds-sat-iga}; \ref{thm:saturated}
\par\noindent\hangindent=1em \isn{sds\_satA}, p.~\pageref{st:sds-satA}; \ref{thm:saturated}
\par\noindent\hangindent=1em \isn{sri\_tab.sds\_satS\_def}, p.~\pageref{st:sds-satS-def}; \ref{thm:saturated}
\par\noindent\hangindent=1em \isn{rga.sds\_tiny\_iga\_eq}, p.~\pageref{st:sds-tiny-iga-eq}; \ref{thm:saturated}
\par\noindent\hangindent=1em \isn{sri\_tab.sds\_usub\_def}, p.~\pageref{st:sds-usub-def}; \ref{thm:saturated}
\par\noindent\hangindent=1em \isn{sds\_host.sds\_valid\_of\_R}, p.~\pageref{st:sds-valid-of-R}; App.~\ref{app:dec}
\par\noindent\hangindent=1em \isn{rga.sdt\_c3\_table\_not\_decided}, p.~\pageref{st:sdt-c3-table-not-decided}; \ref{cor:notdecided}
\par\noindent\hangindent=1em \isn{rga.sdt\_c3\_table\_not\_decidedW}, p.~\pageref{st:sdt-c3-table-not-decidedW}; \ref{cor:notdecided}
\par\noindent\hangindent=1em \isn{rga.sdt\_c3R}, p.~\pageref{st:sdt-c3R}; App.~\ref{app:dec}
\par\noindent\hangindent=1em \isn{rga.sdt\_c3R\_ConIGA}, p.~\pageref{st:sdt-c3R-ConIGA}; \ref{cor:notdecided}
\par\noindent\hangindent=1em \isn{rga.sdt\_c3R\_itb}, p.~\pageref{st:sdt-c3R-itb}; \ref{thm:eqgiv}
\par\noindent\hangindent=1em \isn{gi.sdt\_dec\_vacc\_AccBiv}, p.~\pageref{st:sdt-dec-vacc-AccBiv}; App.~\ref{app:dec}
\par\noindent\hangindent=1em \isn{sdt\_decided}, locale, assumption or constant; \ref{def:decides}
\par\noindent\hangindent=1em \isn{sri\_tab.sdt\_decided\_def}, p.~\pageref{st:sdt-decided-def}; \ref{def:decides}
\par\noindent\hangindent=1em \isn{sdt\_decidedW}, locale, assumption or constant; \ref{def:decides}
\par\noindent\hangindent=1em \isn{sri\_tab.sdt\_decidedW\_def}, p.~\pageref{st:sdt-decidedW-def}; \ref{def:decides}
\par\noindent\hangindent=1em \isn{sri\_tab.sdt\_decidedW\_of\_decided}, p.~\pageref{st:sdt-decidedW-of-decided}; \ref{def:decides}
\par\noindent\hangindent=1em \isn{sdt\_tab.sdt\_E\_tr}, p.~\pageref{st:sdt-E-tr}; App.~\ref{app:dec}
\par\noindent\hangindent=1em \isn{sdt\_host.sdt\_embed}, p.~\pageref{st:sdt-embed}; App.~\ref{app:dec}
\par\noindent\hangindent=1em \isn{sdt\_hostR.sdt\_embedR}, p.~\pageref{st:sdt-embedR}; App.~\ref{app:dec}
\par\noindent\hangindent=1em \isn{rga.sdt\_embedR\_iga\_langW}, p.~\pageref{st:sdt-embedR-iga-langW}; \ref{thm:decided}
\par\noindent\hangindent=1em \isn{sdt\_hostR.sdt\_embedR\_langW}, p.~\pageref{st:sdt-embedR-langW}; App.~\ref{app:dec}
\par\noindent\hangindent=1em \isn{sri\_tab.sdt\_gfixRI}, p.~\pageref{st:sdt-gfixRI}; \ref{def:decides}
\par\noindent\hangindent=1em \isn{sri\_host.sdt\_host\_into}, p.~\pageref{st:sdt-host-into}; App.~\ref{app:dec}
\par\noindent\hangindent=1em \isn{sdt\_hostR.sdt\_hostG}, p.~\pageref{st:sdt-hostG}; App.~\ref{app:dec}
\par\noindent\hangindent=1em \isn{sdt\_hostR.sdt\_hostR\_incl\_full}, p.~\pageref{st:sdt-hostR-incl-full+1}; \ref{def:decides}
\par\noindent\hangindent=1em \isn{sdt\_tab.sdt\_I\_tr}, p.~\pageref{st:sdt-I-tr}; App.~\ref{app:dec}
\par\noindent\hangindent=1em \isn{rga.sdt\_iga\_eqR}, p.~\pageref{st:sdt-iga-eqR}; \ref{thm:decided}
\par\noindent\hangindent=1em \isn{rga.sdt\_iga\_eqRW}, p.~\pageref{st:sdt-iga-eqRW}; \ref{thm:decided}
\par\noindent\hangindent=1em \isn{rga.sdt\_iga\_incl\_tabR}, p.~\pageref{st:sdt-iga-incl-tabR}; \ref{thm:decided}
\par\noindent\hangindent=1em \isn{rga.sdt\_not\_decided\_of\_sep}, p.~\pageref{st:sdt-not-decided-of-sep}; \ref{cor:notdecided}
\par\noindent\hangindent=1em \isn{rga.sdt\_not\_decidedW\_of\_sep}, p.~\pageref{st:sdt-not-decidedW-of-sep}; App.~\ref{app:dec}
\par\noindent\hangindent=1em \isn{rga.sdt\_separationC3R}, p.~\pageref{st:sdt-separationC3R}; \ref{cor:notdecided}
\par\noindent\hangindent=1em \isn{rga.sdt\_separationR}, p.~\pageref{st:sdt-separationR}; \ref{cor:notdecided}
\par\noindent\hangindent=1em \isn{rga.sdt\_T1R}, p.~\pageref{st:sdt-T1R}; App.~\ref{app:dec}
\par\noindent\hangindent=1em \isn{rga.sdt\_T1R\_eq\_giv}, p.~\pageref{st:sdt-T1R-eq-giv}; \S\ref{sec:intro}, \ref{thm:eqgiv}
\par\noindent\hangindent=1em \isn{rga.sdt\_T1R\_WF}, p.~\pageref{st:sdt-T1R-WF}; \ref{cor:notdecided}
\par\noindent\hangindent=1em \isn{sdt\_tab}, locale, assumption or constant; \ref{def:decides}
\par\noindent\hangindent=1em \isn{sdt\_tab\_axioms\_def}, p.~\pageref{st:sdt-tab-axioms-def}; \ref{def:decides}
\par\noindent\hangindent=1em \isn{rga.sdt\_tab\_c3}, p.~\pageref{st:sdt-tab-c3}; \ref{def:decides}
\par\noindent\hangindent=1em \isn{rga.sdt\_tab\_tiny}, p.~\pageref{st:sdt-tab-tiny}; \ref{thm:saturated}
\par\noindent\hangindent=1em \isn{rga.sdt\_tab\_vacc}, p.~\pageref{st:sdt-tab-vacc}; \ref{def:decides}
\par\noindent\hangindent=1em \isn{rga.sdt\_tiny\_decided\_iga}, p.~\pageref{st:sdt-tiny-decided-iga}; \ref{thm:saturated}
\par\noindent\hangindent=1em \isn{sdt\_tab.sdt\_tr\_posR}, p.~\pageref{st:sdt-tr-posR}; App.~\ref{app:dec}
\par\noindent\hangindent=1em \isn{gi.sdt\_vacc\_not\_decided}, p.~\pageref{st:sdt-vacc-not-decided}; \ref{thm:eqgiv}
\par\noindent\hangindent=1em \isn{rga.sdt\_vacc\_table\_not\_decided}, p.~\pageref{st:sdt-vacc-table-not-decided}; \ref{cor:notdecided}
\par\noindent\hangindent=1em \isn{rga.sdt\_vacc\_table\_not\_decidedW\_sep}, p.~\pageref{st:sdt-vacc-table-not-decidedW-sep}; \ref{cor:notdecided}
\par\noindent\hangindent=1em \isn{rga.sgb\_ante\_def}, p.~\pageref{st:sgb-ante-def}; \ref{thm:four}(1)
\par\noindent\hangindent=1em \isn{rga.sgb\_ar\_def}, p.~\pageref{st:sgb-ar-def}; \ref{thm:four}(1)
\par\noindent\hangindent=1em \isn{sgb\_ex.sgb\_B87\_lit1}, p.~\pageref{st:sgb-B87-lit1}; \ref{prop:bh1}
\par\noindent\hangindent=1em \isn{sgb\_ex.sgb\_IH}, p.~\pageref{st:sgb-IH}; App.~\ref{app:four-top}
\par\noindent\hangindent=1em \isn{sgb\_ex.sgb\_m\_all}, p.~\pageref{st:sgb-m-all}; App.~\ref{app:four-top}
\par\noindent\hangindent=1em \isn{rga.sgb\_T\_B87\_lit1}, p.~\pageref{st:sgb-T-B87-lit1}; \ref{prop:bh1}
\par\noindent\hangindent=1em \isn{rga.sgb\_T\_WF}, p.~\pageref{st:sgb-T-WF}; \ref{thm:four}(1), \S\ref{sec:cmp-wfk}
\par\noindent\hangindent=1em \isn{rga.sgb\_T\_WF\_ot1}, p.~\pageref{st:sgb-T-WF-ot1}; \ref{prop:bh1}
\par\noindent\hangindent=1em \isn{sgb\_ex.sgb\_TI}, p.~\pageref{st:sgb-TI}; App.~\ref{app:four-top}
\par\noindent\hangindent=1em \isn{sgb\_ex.sgb\_WF\_bh}, p.~\pageref{st:sgb-WF-bh}; \ref{thm:four}(1), \ref{prop:bh1}
\par\noindent\hangindent=1em \isn{rga.sgbb\_cnt}, p.~\pageref{st:sgbb-cnt}; \ref{prop:bh1}
\par\noindent\hangindent=1em \isn{gcalc\_gfix.sgbb\_g\_WF\_img}, p.~\pageref{st:sgbb-g-WF-img}; \ref{prop:bh1}
\par\noindent\hangindent=1em \isn{rga.sgbb\_gb}, p.~\pageref{st:sgbb-gb}; \ref{prop:bh1}
\par\noindent\hangindent=1em \isn{rga.sgbb\_lt}, p.~\pageref{st:sgbb-lt}; \ref{prop:bh1}
\par\noindent\hangindent=1em \isn{rga.sgbb\_transport}, p.~\pageref{st:sgbb-transport}; \ref{prop:bh1}
\par\noindent\hangindent=1em \isn{rga.sgbb\_val}, p.~\pageref{st:sgbb-val}; \ref{prop:bh1}
\par\noindent\hangindent=1em \isn{sgb\_ex.sgbb\_WF\_ot1}, p.~\pageref{st:sgbb-WF-ot1}; \ref{prop:bh1}
\par\noindent\hangindent=1em \isn{sgf\_host.sgc\_acc\_cnf}, p.~\pageref{st:sgc-acc-cnf+1}; \S\ref{sec:lanecnf}
\par\noindent\hangindent=1em \isn{sgo\_ex.sgc\_B87\_lit\_otk}, p.~\pageref{st:sgc-B87-lit-otk}; \S\ref{sec:cmp-term}
\par\noindent\hangindent=1em \isn{sgf\_host.sgc\_B87\_lit\_T}, p.~\pageref{st:sgc-B87-lit-T}; \ref{prop:bh1}, App.~\ref{app:cmp-top}
\par\noindent\hangindent=1em \isn{rga.sgc\_B87\_lit\_univ}, p.~\pageref{st:sgc-B87-lit-univ}; \ref{prop:bh1}, \S\ref{sec:cmp-term}
\par\noindent\hangindent=1em \isn{sgf\_host.sgc\_B87\_T}, p.~\pageref{st:sgc-B87-T}; \ref{prop:calib}
\par\noindent\hangindent=1em \isn{rga.sgc\_B87\_uni}, p.~\pageref{st:sgc-B87-uni}; \S\ref{sec:cmp-term}
\par\noindent\hangindent=1em \isn{sgf\_host.sgc\_B87\_uni\_T}, p.~\pageref{st:sgc-B87-uni-T}; App.~\ref{app:cmp-top}
\par\noindent\hangindent=1em \isn{rga.sgc\_B87\_uni\_union}, p.~\pageref{st:sgc-B87-uni-union}; \S\ref{sec:cmp-term}
\par\noindent\hangindent=1em \isn{sgf\_host.sgc\_ConOf\_of\_gentzen}, p.~\pageref{st:sgc-ConOf-of-gentzen}; \ref{prop:calib}
\par\noindent\hangindent=1em \isn{sgf\_host.sgc\_ConRGA\_of\_gentzen}, p.~\pageref{st:sgc-ConRGA-of-gentzen}; \ref{prop:calib}
\par\noindent\hangindent=1em \isn{sgf\_host.sgc\_GTI\_of\_WF}, p.~\pageref{st:sgc-GTI-of-WF}; \ref{prop:calib}
\par\noindent\hangindent=1em \isn{sgf\_host.sgc\_GTI\_of\_WF\_R}, p.~\pageref{st:sgc-GTI-of-WF-R}; App.~\ref{app:cmp-top}
\par\noindent\hangindent=1em \isn{rga.sgc\_lit\_of\_T}, p.~\pageref{st:sgc-lit-of-T}; App.~\ref{app:cmp-top}
\par\noindent\hangindent=1em \isn{sgf\_host.sgc\_via}, p.~\pageref{st:sgc-via}; App.~\ref{app:cmp-top}
\par\noindent\hangindent=1em \isn{rga.sgcUni\_def}, p.~\pageref{st:sgcUni-def}; \S\ref{sec:cmp-term}
\par\noindent\hangindent=1em \isn{rga.sgcw\_B87W}, p.~\pageref{st:sgcw-B87W}; \S\ref{sec:cmp-term}, \S\ref{sec:cmp-wfq}
\par\noindent\hangindent=1em \isn{rga.sgcw\_B87W\_sc}, p.~\pageref{st:sgcw-B87W-sc}; \ref{thm:cderive}
\par\noindent\hangindent=1em \isn{sgf\_host.sgcw\_lit\_of\_accT}, p.~\pageref{st:sgcw-lit-of-accT}; \S\ref{sec:cmp-wfq}
\par\noindent\hangindent=1em \isn{rga.sgcw\_od\_pjp}, p.~\pageref{st:sgcw-od-pjp}; \S\ref{app:cmp-bound}
\par\noindent\hangindent=1em \isn{rga.sgcw\_od\_read}, p.~\pageref{st:sgcw-od-read}; \S\ref{sec:cmp-wfq}
\par\noindent\hangindent=1em \isn{rga.sgcw\_rd}, p.~\pageref{st:sgcw-rd}; \S\ref{sec:cmp-limits}
\par\noindent\hangindent=1em \isn{rga.sgcw\_reading}, p.~\pageref{st:sgcw-reading}; \S\ref{app:cmp-bound}
\par\noindent\hangindent=1em \isn{rga.sgcw\_WF\_of\_acc}, p.~\pageref{st:sgcw-WF-of-acc}; \ref{thm:four}
\par\noindent\hangindent=1em \isn{rga.sgcw\_WF\_q}, p.~\pageref{st:sgcw-WF-q}; \ref{thm:four}(4)
\par\noindent\hangindent=1em \isn{sgf\_host.sgcw\_WF\_T}, p.~\pageref{st:sgcw-WF-T}; App.~\ref{app:four-top}
\par\noindent\hangindent=1em \isn{rga.sgcWLit\_def}, p.~\pageref{st:sgcWLit-def}; \S\ref{sec:cmp-wfq}
\par\noindent\hangindent=1em \isn{rga.sgd\_P0\_ati\_not\_admissible}, p.~\pageref{st:sgd-P0-ati-not-admissible}; \ref{prop:re}
\par\noindent\hangindent=1em \isn{rga.sgd\_P0\_halting\_undecided}, p.~\pageref{st:sgd-P0-halting-undecided}; \ref{prop:re}
\par\noindent\hangindent=1em \isn{rga.sgd\_P0\_no\_biv}, p.~\pageref{st:sgd-P0-no-biv}; \ref{prop:re}
\par\noindent\hangindent=1em \isn{rga.sgd\_P0\_pg}, p.~\pageref{st:sgd-P0-pg}; \ref{thm:pg}
\par\noindent\hangindent=1em \isn{rga.sgd\_P0\_tab\_re}, p.~\pageref{st:sgd-P0-tab-re}; \ref{thm:pg}
\par\noindent\hangindent=1em \isn{rga.sgd\_P0\_tab\_rev}, p.~\pageref{st:sgd-P0-tab-rev}; App.~\ref{app:s4-top}
\par\noindent\hangindent=1em \isn{rga.sgd\_P0\_thms\_re}, p.~\pageref{st:sgd-P0-thms-re}; \ref{prop:re}
\par\noindent\hangindent=1em \isn{rga.sgd\_tab\_re}, p.~\pageref{st:sgd-tab-re}; App.~\ref{app:s4-top}
\par\noindent\hangindent=1em \isn{sgf\_ex.sgf\_acc\_C\_step}, p.~\pageref{st:sgf-acc-C-step}; \S\ref{sec:worked}
\par\noindent\hangindent=1em \isn{sgf\_ex.sgf\_acc\_ir\_gfix}, p.~\pageref{st:sgf-acc-ir-gfix}; \ref{prop:kit}
\par\noindent\hangindent=1em \isn{sgf\_ex.sgf\_acc\_no\_self\_succ}, p.~\pageref{st:sgf-acc-no-self-succ}; \S\ref{sec:worked}
\par\noindent\hangindent=1em \isn{sgf\_ex.sgf\_acc\_pos}, p.~\pageref{st:sgf-acc-pos}; App.~\ref{app:kit-top}
\par\noindent\hangindent=1em \isn{sgf\_ex.sgf\_acc\_TI}, p.~\pageref{st:sgf-acc-TI}; \S\ref{sec:worked}
\par\noindent\hangindent=1em \isn{sgf\_ex.sgf\_acc\_W\_all}, p.~\pageref{st:sgf-acc-W-all}; \S\ref{sec:worked}
\par\noindent\hangindent=1em \isn{sgf\_ex.sgf\_acc\_W\_any}, p.~\pageref{st:sgf-acc-W-any}; App.~\ref{app:kit-top}
\par\noindent\hangindent=1em \isn{sgf\_ex.sgf\_acc\_W\_intro}, p.~\pageref{st:sgf-acc-W-intro}; \S\ref{sec:worked}
\par\noindent\hangindent=1em \isn{sgf\_ex.sgf\_acc\_W\_num}, p.~\pageref{st:sgf-acc-W-num}; App.~\ref{app:kit-top}
\par\noindent\hangindent=1em \isn{sgf\_ex.sgf\_acc\_W\_suc}, p.~\pageref{st:sgf-acc-W-suc}; \S\ref{sec:worked}
\par\noindent\hangindent=1em \isn{sgf\_ex.sgf\_acc\_W\_zero}, p.~\pageref{st:sgf-acc-W-zero}; \S\ref{sec:worked}
\par\noindent\hangindent=1em \isn{sgf\_hostv.sgf\_consistent}, p.~\pageref{st:sgf-consistent}; \ref{thm:sound}
\par\noindent\hangindent=1em \isn{sgf\_hostv.sgf\_consistent\_at}, p.~\pageref{st:sgf-consistent-at}; \ref{thm:sound}, \ref{rem:bound}
\par\noindent\hangindent=1em \isn{sgf\_hostv.sgf\_disj\_prop}, p.~\pageref{st:sgf-disj-prop}; \S\ref{sec:intro}, \ref{cor:props}, \S\ref{sec:cmp-other}
\par\noindent\hangindent=1em \isn{sgf\_ex}, locale, assumption or constant; \ref{prop:kit}
\par\noindent\hangindent=1em \isn{sri\_tab.sgf\_gfixI}, p.~\pageref{st:sgf-gfixI}; \S\ref{sec:gfix}
\par\noindent\hangindent=1em \isn{sgf\_host.sgf\_ir\_gfix}, p.~\pageref{st:sgf-ir-gfix}; App.~\ref{app:s4-top}, \S\ref{app:cmp-interp}
\par\noindent\hangindent=1em \isn{sri\_tab.sgf\_neg\_all}, p.~\pageref{st:sgf-neg-all}; \S\ref{sec:gfix}
\par\noindent\hangindent=1em \isn{sri\_tab.sgf\_neg\_nf}, p.~\pageref{st:sgf-neg-nf}; \S\ref{sec:gfix}
\par\noindent\hangindent=1em \isn{sri\_tab.sgf\_neg\_not}, p.~\pageref{st:sgf-neg-not}; \S\ref{sec:gfix}
\par\noindent\hangindent=1em \isn{sri\_tab.sgf\_neg\_or}, p.~\pageref{st:sgf-neg-or}; \S\ref{sec:gfix}
\par\noindent\hangindent=1em \isn{sgf\_hostv.sgf\_not\_all\_witness}, p.~\pageref{st:sgf-not-all-witness}; \ref{cor:props}
\par\noindent\hangindent=1em \isn{sri\_tab.sgf\_pos\_all}, p.~\pageref{st:sgf-pos-all}; \S\ref{sec:gfix}
\par\noindent\hangindent=1em \isn{sri\_tab.sgf\_pos\_app}, p.~\pageref{st:sgf-pos-app}; \S\ref{sec:gfix}
\par\noindent\hangindent=1em \isn{sri\_tab.sgf\_pos\_nf}, p.~\pageref{st:sgf-pos-nf}; \S\ref{sec:gfix}
\par\noindent\hangindent=1em \isn{sri\_tab.sgf\_pos\_noRI\_iff}, p.~\pageref{st:sgf-pos-noRI-iff}; \S\ref{sec:gfix}, \ref{def:decides}
\par\noindent\hangindent=1em \isn{sri\_tab.sgf\_pos\_not}, p.~\pageref{st:sgf-pos-not}; \S\ref{sec:gfix}
\par\noindent\hangindent=1em \isn{sri\_tab.sgf\_pos\_or}, p.~\pageref{st:sgf-pos-or}; \S\ref{sec:gfix}
\par\noindent\hangindent=1em \isn{sri\_tab.sgf\_pos\_ri}, p.~\pageref{st:sgf-pos-ri}; \S\ref{sec:gfix}
\par\noindent\hangindent=1em \isn{rga.sgf\_pred}, p.~\pageref{st:sgf-pred}; \S\ref{sec:worked}
\par\noindent\hangindent=1em \isn{rga.sgf\_pred\_tab}, p.~\pageref{st:sgf-pred-tab}; \ref{def:table}, \S\ref{sec:worked}
\par\noindent\hangindent=1em \isn{sgf\_hostv.sgf\_ri\_iff}, p.~\pageref{st:sgf-ri-iff}; \ref{cor:props}
\par\noindent\hangindent=1em \isn{rga.sgf\_slot\_0}, p.~\pageref{st:sgf-slot-0}; \S\ref{sec:gfix}
\par\noindent\hangindent=1em \isn{rga.sgf\_slot\_S}, p.~\pageref{st:sgf-slot-S}; \S\ref{sec:gfix}
\par\noindent\hangindent=1em \isn{rga.sgf\_slot\_var}, p.~\pageref{st:sgf-slot-var}; \S\ref{sec:gfix}
\par\noindent\hangindent=1em \isn{rga.sgf\_sound}, p.~\pageref{st:sgf-sound}; \ref{thm:sound}
\par\noindent\hangindent=1em \isn{sgf\_hostv.sgf\_true\_iff}, p.~\pageref{st:sgf-true-iff}; \ref{thm:sound}
\par\noindent\hangindent=1em \isn{rga.sgfpred\_consistent}, p.~\pageref{st:sgfpred-consistent}; App.~\ref{app:kit-top}
\par\noindent\hangindent=1em \isn{rga.sgfpred\_no\_self\_succ}, p.~\pageref{st:sgfpred-no-self-succ}; \S\ref{sec:worked}
\par\noindent\hangindent=1em \isn{rga.sgfpred\_W\_all}, p.~\pageref{st:sgfpred-W-all}; \S\ref{sec:worked}
\par\noindent\hangindent=1em \isn{rga.sgfpred\_W\_true}, p.~\pageref{st:sgfpred-W-true}; App.~\ref{app:kit-top}
\par\noindent\hangindent=1em \isn{rga.sgfr\_c\_def}, p.~\pageref{st:sgfr-c-def}; \ref{prop:slotgram}
\par\noindent\hangindent=1em \isn{rga.sgfr\_contra}, p.~\pageref{st:sgfr-contra}; \ref{prop:slotgram}
\par\noindent\hangindent=1em \isn{rga.sgfr\_contra\_both}, p.~\pageref{st:sgfr-contra-both}; \ref{prop:slotgram}
\par\noindent\hangindent=1em \isn{sri\_host0.sgfr\_contra\_gen}, p.~\pageref{st:sgfr-contra-gen}; \ref{prop:slotgram}
\par\noindent\hangindent=1em \isn{sri\_tab.sgfR\_gfix}, locale, assumption or constant; \ref{prop:slotgram}
\par\noindent\hangindent=1em \isn{rga.sgfr\_host}, p.~\pageref{st:sgfr-host}; \ref{prop:slotgram}
\par\noindent\hangindent=1em \isn{rga.sgfr\_host\_both}, p.~\pageref{st:sgfr-host-both}; \ref{prop:slotgram}
\par\noindent\hangindent=1em \isn{rga.sgfr\_landed\_consistent}, p.~\pageref{st:sgfr-landed-consistent}; \ref{prop:slotgram}
\par\noindent\hangindent=1em \isn{rga.sgfr\_landed\_sound}, p.~\pageref{st:sgfr-landed-sound}; \ref{prop:slotgram}
\par\noindent\hangindent=1em \isn{sri\_host0.sgfr\_N\_of\_neg}, p.~\pageref{st:sgfr-N-of-neg}; \ref{prop:slotgram}
\par\noindent\hangindent=1em \isn{sri\_tab.sgfR\_neg}, locale, assumption or constant; \ref{prop:slotgram}
\par\noindent\hangindent=1em \isn{rga.sgfr\_not\_pos\_landed}, p.~\pageref{st:sgfr-not-pos-landed}; \ref{prop:slotgram}
\par\noindent\hangindent=1em \isn{sri\_tab.sgfR\_of\_gfix}, p.~\pageref{st:sgfR-of-gfix}; \ref{prop:slotgram}
\par\noindent\hangindent=1em \isn{sri\_tab.sgfR\_of\_sgf}, p.~\pageref{st:sgfR-of-sgf}; \ref{prop:slotgram}
\par\noindent\hangindent=1em \isn{rga.sgfr\_Phi\_def}, p.~\pageref{st:sgfr-Phi-def}; \ref{prop:slotgram}
\par\noindent\hangindent=1em \isn{sri\_tab.sgfR\_pos}, locale, assumption or constant; \ref{prop:slotgram}
\par\noindent\hangindent=1em \isn{rga.sgfr\_pos\_relaxed}, p.~\pageref{st:sgfr-pos-relaxed}; \ref{prop:slotgram}
\par\noindent\hangindent=1em \isn{sri\_tab.sgfR\_pos\_ri}, p.~\pageref{st:sgfR-pos-ri}; \ref{prop:slotgram}
\par\noindent\hangindent=1em \isn{rga.sgk\_B87\_lit}, p.~\pageref{st:sgk-B87-lit}; \S\ref{sec:cmp-upper}
\par\noindent\hangindent=1em \isn{rga.sgk\_WF\_otk}, p.~\pageref{st:sgk-WF-otk}; \S\ref{sec:cmp-upper}
\par\noindent\hangindent=1em \isn{rga.sgl\_ante0\_def}, p.~\pageref{st:sgl-ante0-def}; \ref{def:table}, \ref{thm:four}(3)
\par\noindent\hangindent=1em \isn{rga.sgl\_ar0\_def}, p.~\pageref{st:sgl-ar0-def}; \ref{thm:four}(3)
\par\noindent\hangindent=1em \isn{rga.sgl\_not\_old}, p.~\pageref{st:sgl-not-old}; \ref{thm:four}(3)
\par\noindent\hangindent=1em \isn{rga.sgl\_rk0\_def}, p.~\pageref{st:sgl-rk0-def}; \ref{thm:four}(3)
\par\noindent\hangindent=1em \isn{rga.sgl\_tab}, p.~\pageref{st:sgl-tab}; \ref{def:table}, \ref{thm:four}(3)
\par\noindent\hangindent=1em \isn{rga.sgl\_WF\_omega\_tab}, p.~\pageref{st:sgl-WF-omega-tab}; \ref{thm:four}(3), \S\ref{sec:cmp-wfw}
\par\noindent\hangindent=1em \isn{sgl\_k.sgl\_WIH}, p.~\pageref{st:sgl-WIH}; App.~\ref{app:four-top}
\par\noindent\hangindent=1em \isn{sgl\_k.sgl\_WTI}, p.~\pageref{st:sgl-WTI}; App.~\ref{app:four-top}
\par\noindent\hangindent=1em \isn{sri\_sound.sgm\_ati\_not\_admissible\_re}, p.~\pageref{st:sgm-ati-not-admissible-re}; App.~\ref{app:s4-top}
\par\noindent\hangindent=1em \isn{sri\_tab\_re.sgm\_der\_pr}, p.~\pageref{st:sgm-der-pr}; App.~\ref{app:s4-top}
\par\noindent\hangindent=1em \isn{sri\_tab\_rev.sgm\_gfix\_ati\_not\_admissible}, p.~\pageref{st:sgm-gfix-ati-not-admissible}; App.~\ref{app:s4-top}
\par\noindent\hangindent=1em \isn{sri\_tab\_re.sgm\_gfix\_entails\_re}, p.~\pageref{st:sgm-gfix-entails-re}; App.~\ref{app:s4-top}
\par\noindent\hangindent=1em \isn{sri\_tab\_rev.sgm\_gfix\_halting\_undecided}, p.~\pageref{st:sgm-gfix-halting-undecided+1}; \S\ref{sec:intro}, \ref{prop:re}, \S\ref{sec:cmp-other}
\par\noindent\hangindent=1em \isn{sri\_tab\_re.sgm\_gfix\_host}, p.~\pageref{st:sgm-gfix-host}; App.~\ref{app:s4-top}
\par\noindent\hangindent=1em \isn{sri\_tab\_re.sgm\_gfix\_n2pr\_der}, p.~\pageref{st:sgm-gfix-n2pr-der}; App.~\ref{app:s4-top}
\par\noindent\hangindent=1em \isn{sri\_tab\_rev.sgm\_gfix\_no\_biv}, p.~\pageref{st:sgm-gfix-no-biv+1}; \ref{prop:re}
\par\noindent\hangindent=1em \isn{sri\_tab\_rev.sgm\_gfix\_pg}, p.~\pageref{st:sgm-gfix-pg+1}; \S\ref{sec:intro}, \ref{thm:pg}
\par\noindent\hangindent=1em \isn{sri\_tab\_rev.sgm\_gfix\_sound}, p.~\pageref{st:sgm-gfix-sound}; App.~\ref{app:s4-top}
\par\noindent\hangindent=1em \isn{sri\_tab\_re.sgm\_gfix\_thms\_re}, p.~\pageref{st:sgm-gfix-thms-re+1}; \ref{prop:re}
\par\noindent\hangindent=1em \isn{sri\_sound.sgm\_halting\_undecided\_re}, p.~\pageref{st:sgm-halting-undecided-re}; App.~\ref{app:s4-top}
\par\noindent\hangindent=1em \isn{sri\_tab\_re.sgm\_n2pr\_der}, p.~\pageref{st:sgm-n2pr-der}; App.~\ref{app:s4-top}
\par\noindent\hangindent=1em \isn{sri\_tab.sgm\_neg\_iff}, p.~\pageref{st:sgm-neg-iff}; App.~\ref{app:s4-top}
\par\noindent\hangindent=1em \isn{sri\_sound.sgm\_no\_biv\_re}, p.~\pageref{st:sgm-no-biv-re}; App.~\ref{app:s4-top}
\par\noindent\hangindent=1em \isn{sri\_sound.sgm\_ouniv\_sound}, p.~\pageref{st:sgm-ouniv-sound}; App.~\ref{app:s4-top}
\par\noindent\hangindent=1em \isn{rga.sgm\_pg}, locale, assumption or constant; \ref{def:pg}
\par\noindent\hangindent=1em \isn{rga.sgm\_pg\_def}, p.~\pageref{st:sgm-pg-def}; \ref{def:pg}
\par\noindent\hangindent=1em \isn{rga.sgm\_pg\_iff}, p.~\pageref{st:sgm-pg-iff}; \ref{def:pg}
\par\noindent\hangindent=1em \isn{sri\_tab.sgm\_pos\_iff}, p.~\pageref{st:sgm-pos-iff}; App.~\ref{app:s4-top}
\par\noindent\hangindent=1em \isn{sri\_tab\_re.sgm\_primrec\_gfix\_iff}, p.~\pageref{st:sgm-primrec-gfix-iff}; App.~\ref{app:s4-top}
\par\noindent\hangindent=1em \isn{sgf\_host0.sgo\_cIH}, p.~\pageref{st:sgo-cIH}; App.~\ref{app:four-top}
\par\noindent\hangindent=1em \isn{sgf\_host0.sgo\_cTI}, p.~\pageref{st:sgo-cTI}; App.~\ref{app:four-top}
\par\noindent\hangindent=1em \isn{sgo\_M}, p.~\pageref{st:sgo-M}; \ref{thm:four}(2)
\par\noindent\hangindent=1em \isn{sgo\_ex.sgo\_WF\_otk}, p.~\pageref{st:sgo-WF-otk}; \ref{thm:four}(2)
\par\noindent\hangindent=1em \isn{rga.sgq\_acc\_all}, p.~\pageref{st:sgq-acc-all}; \ref{thm:four}(4)
\par\noindent\hangindent=1em \isn{sgq\_lkf.sgq\_acc\_all\_lk}, p.~\pageref{st:sgq-acc-all-lk}; App.~\ref{app:ct-top}
\par\noindent\hangindent=1em \isn{rga.sgq\_ante0\_def}, p.~\pageref{st:sgq-ante0-def}; \ref{thm:four}(4)
\par\noindent\hangindent=1em \isn{rga.sgq\_k\_inst}, p.~\pageref{st:sgq-k-inst}; App.~\ref{app:four-top}
\par\noindent\hangindent=1em \isn{rga.sgq\_ordv}, p.~\pageref{st:sgq-ordv}; \S\ref{sec:cmp-how}
\par\noindent\hangindent=1em \isn{rga.sgq\_tab}, p.~\pageref{st:sgq-tab}; App.~\ref{app:four-top}
\par\noindent\hangindent=1em \isn{rga.sgq\_wf}, p.~\pageref{st:sgq-wf}; \ref{thm:four}(4), \S\ref{sec:cmp-how}
\par\noindent\hangindent=1em \isn{sgf\_hostv.sgq\_wf\_of\_acc\_all}, p.~\pageref{st:sgq-wf-of-acc-all}; App.~\ref{app:cmp-top}
\par\noindent\hangindent=1em \isn{rga.sgq\_wf\_terms}, p.~\pageref{st:sgq-wf-terms}; \ref{thm:four}(4)
\par\noindent\hangindent=1em \isn{sgf\_ex.sgr\_acc\_ind}, p.~\pageref{st:sgr-acc-ind}; \ref{prop:kit}
\par\noindent\hangindent=1em \isn{sgf\_ex.sgr\_BdE0}, p.~\pageref{st:sgr-BdE0}; \ref{prop:kit}
\par\noindent\hangindent=1em \isn{sgf\_ex.sgr\_D\_to\_RI}, p.~\pageref{st:sgr-D-to-RI}; \ref{prop:kit}
\par\noindent\hangindent=1em \isn{sgf\_ex.sgr\_pacc\_all}, p.~\pageref{st:sgr-pacc-all}; App.~\ref{app:kit-top}
\par\noindent\hangindent=1em \isn{rga.sgr\_pred\_acc\_all}, p.~\pageref{st:sgr-pred-acc-all}; \S\ref{sec:worked}
\par\noindent\hangindent=1em \isn{rga.sgr\_pred\_W\_iff\_acc}, p.~\pageref{st:sgr-pred-W-iff-acc}; \S\ref{sec:worked}
\par\noindent\hangindent=1em \isn{rga.sgr\_predR\_def}, p.~\pageref{st:sgr-predR-def}; \S\ref{sec:worked}
\par\noindent\hangindent=1em \isn{sgf\_ex.sgr\_pW\_iff\_acc}, p.~\pageref{st:sgr-pW-iff-acc}; App.~\ref{app:kit-top}
\par\noindent\hangindent=1em \isn{sgf\_ex.sgr\_RI\_to\_D}, p.~\pageref{st:sgr-RI-to-D}; \ref{prop:kit}
\par\noindent\hangindent=1em \isn{sgs\_emb}, p.~\pageref{st:sgs-emb}; App.~\ref{app:four-top}
\par\noindent\hangindent=1em \isn{gi.sgs\_not\_acc\_sgq}, p.~\pageref{st:sgs-not-acc-sgq}; \ref{thm:four}(4)
\par\noindent\hangindent=1em \isn{gi.sgs\_not\_WF\_bOpC}, p.~\pageref{st:sgs-not-WF-bOpC}; \ref{thm:four}(1)
\par\noindent\hangindent=1em \isn{gi.sgs\_not\_WF\_oOpC}, p.~\pageref{st:sgs-not-WF-oOpC}; \ref{thm:four}(3)
\par\noindent\hangindent=1em \isn{gi.sgs\_not\_WF\_oOpCK}, p.~\pageref{st:sgs-not-WF-oOpCK}; \ref{thm:four}(2)
\par\noindent\hangindent=1em \isn{gi.sgs\_not\_WF\_sgq}, p.~\pageref{st:sgs-not-WF-sgq}; \ref{thm:four}(4)
\par\noindent\hangindent=1em \isn{rga.sgs\_rel\_bOpC}, p.~\pageref{st:sgs-rel-bOpC}; App.~\ref{app:four-top}
\par\noindent\hangindent=1em \isn{rga.sgs\_rel\_oOpC}, p.~\pageref{st:sgs-rel-oOpC}; App.~\ref{app:four-top}
\par\noindent\hangindent=1em \isn{rga.sgs\_rel\_oOpCK}, p.~\pageref{st:sgs-rel-oOpCK}; App.~\ref{app:four-top}
\par\noindent\hangindent=1em \isn{rga.sgs\_rel\_sgq}, p.~\pageref{st:sgs-rel-sgq}; \ref{thm:four}(4)
\par\noindent\hangindent=1em \isn{rga.sgs\_separation\_acc\_q}, p.~\pageref{st:sgs-separation-acc-q}; \ref{thm:four}(4)
\par\noindent\hangindent=1em \isn{rga.sgs\_separation\_bh}, p.~\pageref{st:sgs-separation-bh}; \ref{thm:four}(1)
\par\noindent\hangindent=1em \isn{rga.sgs\_separation\_omega}, p.~\pageref{st:sgs-separation-omega}; \ref{thm:four}(3)
\par\noindent\hangindent=1em \isn{rga.sgs\_separation\_otk}, p.~\pageref{st:sgs-separation-otk}; \ref{thm:four}(2)
\par\noindent\hangindent=1em \isn{rga.sgs\_separation\_q}, p.~\pageref{st:sgs-separation-q}; \ref{thm:four}(4)
\par\noindent\hangindent=1em \isn{rga.sgsc\_separation}, p.~\pageref{st:sgsc-separation}; \ref{thm:cderive}
\par\noindent\hangindent=1em \isn{rga.sgsc\_WF}, p.~\pageref{st:sgsc-WF}; \ref{thm:cderive}
\par\noindent\hangindent=1em \isn{sri\_host0.sgsi\_A\_suc}, p.~\pageref{st:sgsi-A-suc}; App.~\ref{app:pf-ctl}
\par\noindent\hangindent=1em \isn{rga.sgsi\_ante\_inst}, p.~\pageref{st:sgsi-ante-inst}; \ref{prop:indrule}
\par\noindent\hangindent=1em \isn{rga.sgsi\_anteS\_def}, p.~\pageref{st:sgsi-anteS-def}; \ref{prop:indrule}
\par\noindent\hangindent=1em \isn{sgsi\_B\_antitone}, p.~\pageref{st:sgsi-B-antitone}; \ref{prop:indrule}
\par\noindent\hangindent=1em \isn{rga.sgsi\_bodyS\_def}, p.~\pageref{st:sgsi-bodyS-def}; \ref{prop:indrule}
\par\noindent\hangindent=1em \isn{rga.sgsi\_bot\_iff\_even}, p.~\pageref{st:sgsi-bot-iff-even}; \ref{prop:indrule}
\par\noindent\hangindent=1em \isn{rga.sgsi\_bot\_iff\_even\_noX}, p.~\pageref{st:sgsi-bot-iff-even-noX}; App.~\ref{app:pf-ctl}
\par\noindent\hangindent=1em \isn{sri\_host.sgsi\_closure}, p.~\pageref{st:sgsi-closure}; \ref{prop:indrule}
\par\noindent\hangindent=1em \isn{sri\_host.sgsi\_closure0}, p.~\pageref{st:sgsi-closure0}; \ref{prop:indrule}
\par\noindent\hangindent=1em \isn{rga.sgsi\_dich\_noX}, p.~\pageref{st:sgsi-dich-noX}; App.~\ref{app:pf-ctl}
\par\noindent\hangindent=1em \isn{rga.sgsi\_ent\_differ}, p.~\pageref{st:sgsi-ent-differ}; \ref{prop:indrule}
\par\noindent\hangindent=1em \isn{rga.sgsi\_ent\_differ\_noX}, p.~\pageref{st:sgsi-ent-differ-noX}; \ref{prop:indrule}
\par\noindent\hangindent=1em \isn{rga.sgsi\_even\_bot}, p.~\pageref{st:sgsi-even-bot}; \S\ref{sec:tables}, App.~\ref{app:pf-ctl}
\par\noindent\hangindent=1em \isn{sri\_host0.sgsi\_excl}, p.~\pageref{st:sgsi-excl}; App.~\ref{app:pf-ctl}
\par\noindent\hangindent=1em \isn{rga.sgsi\_ext\_bot}, p.~\pageref{st:sgsi-ext-bot}; \ref{prop:indrule}
\par\noindent\hangindent=1em \isn{sri\_host0.sgsi\_ext\_bot\_gen}, p.~\pageref{st:sgsi-ext-bot-gen}; App.~\ref{app:pf-ctl}
\par\noindent\hangindent=1em \isn{rga.sgsi\_ext\_bot\_noE}, p.~\pageref{st:sgsi-ext-bot-noE}; \ref{prop:indrule}
\par\noindent\hangindent=1em \isn{sri\_host0.sgsi\_ext\_bot\_noE\_gen}, p.~\pageref{st:sgsi-ext-bot-noE-gen}; App.~\ref{app:pf-ctl}
\par\noindent\hangindent=1em \isn{rga.sgsi\_ext\_bot\_noE\_noX}, p.~\pageref{st:sgsi-ext-bot-noE-noX}; \ref{prop:indrule}
\par\noindent\hangindent=1em \isn{rga.sgsi\_ext\_bot\_noX}, p.~\pageref{st:sgsi-ext-bot-noX}; \ref{prop:indrule}
\par\noindent\hangindent=1em \isn{sri\_host0.sgsi\_F0\_bot\_row}, p.~\pageref{st:sgsi-F0-bot-row}; App.~\ref{app:pf-ctl}
\par\noindent\hangindent=1em \isn{rga.sgsi\_F\_iff\_odd\_noX}, p.~\pageref{st:sgsi-F-iff-odd-noX}; App.~\ref{app:pf-ctl}
\par\noindent\hangindent=1em \isn{rga.sgsi\_F\_set\_odd}, p.~\pageref{st:sgsi-F-set-odd}; \ref{prop:indrule}
\par\noindent\hangindent=1em \isn{rga.sgsi\_F\_set\_odd\_noX}, p.~\pageref{st:sgsi-F-set-odd-noX}; \ref{prop:indrule}
\par\noindent\hangindent=1em \isn{rga.sgsi\_from\_F1}, p.~\pageref{st:sgsi-from-F1}; \ref{prop:indrule}
\par\noindent\hangindent=1em \isn{sri\_host0.sgsi\_from\_F1\_gen}, p.~\pageref{st:sgsi-from-F1-gen}; App.~\ref{app:pf-ctl}
\par\noindent\hangindent=1em \isn{rga.sgsi\_from\_F1\_noX}, p.~\pageref{st:sgsi-from-F1-noX}; \ref{prop:indrule}
\par\noindent\hangindent=1em \isn{rga.sgsi\_host\_g}, p.~\pageref{st:sgsi-host-g}; App.~\ref{app:pf-ctl}
\par\noindent\hangindent=1em \isn{rga.sgsi\_host\_n}, p.~\pageref{st:sgsi-host-n}; App.~\ref{app:pf-ctl}
\par\noindent\hangindent=1em \isn{sri\_host0.sgsi\_I1\_row}, p.~\pageref{st:sgsi-I1-row}; App.~\ref{app:pf-ctl}
\par\noindent\hangindent=1em \isn{sri\_host0.sgsi\_I\_suc}, p.~\pageref{st:sgsi-I-suc}; App.~\ref{app:pf-ctl}
\par\noindent\hangindent=1em \isn{sri\_host0.sgsi\_iff\_gen}, p.~\pageref{st:sgsi-iff-gen}; App.~\ref{app:pf-ctl}
\par\noindent\hangindent=1em \isn{sri\_tab.sgsi\_indI}, p.~\pageref{st:sgsi-indI}; \ref{prop:indrule}
\par\noindent\hangindent=1em \isn{rga.sgsi\_lt\_suc}, p.~\pageref{st:sgsi-lt-suc}; App.~\ref{app:pf-ctl}
\par\noindent\hangindent=1em \isn{rga.sgsi\_nante\_def}, p.~\pageref{st:sgsi-nante-def}; App.~\ref{app:pf-ctl}
\par\noindent\hangindent=1em \isn{rga.sgsi\_nconsistent}, p.~\pageref{st:sgsi-nconsistent}; \S\ref{sec:indrule}
\par\noindent\hangindent=1em \isn{rga.sgsi\_nconsistent\_gfix}, p.~\pageref{st:sgsi-nconsistent-gfix}; \S\ref{sec:indrule}
\par\noindent\hangindent=1em \isn{rga.sgsi\_ngd}, p.~\pageref{st:sgsi-ngd}; App.~\ref{app:pf-ctl}
\par\noindent\hangindent=1em \isn{sri\_host0.sgsi\_not\_admissible\_gen}, p.~\pageref{st:sgsi-not-admissible-gen}; App.~\ref{app:pf-ctl}
\par\noindent\hangindent=1em \isn{rga.sgsi\_not\_admissible\_gfix}, p.~\pageref{st:sgsi-not-admissible-gfix}; \ref{prop:indrule}
\par\noindent\hangindent=1em \isn{rga.sgsi\_not\_admissible\_noX}, p.~\pageref{st:sgsi-not-admissible-noX}; \ref{prop:indrule}
\par\noindent\hangindent=1em \isn{rga.sgsi\_nsound}, p.~\pageref{st:sgsi-nsound}; App.~\ref{app:pf-ctl}
\par\noindent\hangindent=1em \isn{rga.sgsi\_nsound\_gfix}, p.~\pageref{st:sgsi-nsound-gfix}; App.~\ref{app:pf-ctl}
\par\noindent\hangindent=1em \isn{rga.sgsi\_ntab}, p.~\pageref{st:sgsi-ntab}; \S\ref{sec:indrule}
\par\noindent\hangindent=1em \isn{rga.sgsi\_odd\_F}, p.~\pageref{st:sgsi-odd-F}; \S\ref{sec:tables}, App.~\ref{app:pf-ctl}
\par\noindent\hangindent=1em \isn{sri\_host0.sgsi\_par\_gen}, p.~\pageref{st:sgsi-par-gen}; App.~\ref{app:pf-ctl}
\par\noindent\hangindent=1em \isn{sgsi\_prefix\_not1}, p.~\pageref{st:sgsi-prefix-not1}; \ref{prop:indrule}
\par\noindent\hangindent=1em \isn{rga.sgsi\_rows\_differ}, p.~\pageref{st:sgsi-rows-differ}; App.~\ref{app:pf-ctl}
\par\noindent\hangindent=1em \isn{rga.sgsi\_rows\_differ\_noX}, p.~\pageref{st:sgsi-rows-differ-noX}; App.~\ref{app:pf-ctl}
\par\noindent\hangindent=1em \isn{rga.sgsi\_rows\_g}, p.~\pageref{st:sgsi-rows-g}; \ref{prop:indrule}
\par\noindent\hangindent=1em \isn{rga.sgsi\_rows\_n}, p.~\pageref{st:sgsi-rows-n}; \ref{prop:indrule}
\par\noindent\hangindent=1em \isn{rga.sgsi\_S0\_def}, p.~\pageref{st:sgsi-S0-def}; \ref{prop:indrule}
\par\noindent\hangindent=1em \isn{rga.sgsi\_S\_def}, p.~\pageref{st:sgsi-S-def}; \ref{prop:indrule}
\par\noindent\hangindent=1em \isn{sgsi\_unfold\_unique}, p.~\pageref{st:sgsi-unfold-unique}; \ref{prop:indrule}
\par\noindent\hangindent=1em \isn{rga.sgsi\_Xg\_def}, p.~\pageref{st:sgsi-Xg-def}; \ref{prop:indrule}
\par\noindent\hangindent=1em \isn{rga.sgsi\_Xn\_def}, p.~\pageref{st:sgsi-Xn-def}; \ref{prop:indrule}
\par\noindent\hangindent=1em \isn{sgsiB\_0}, p.~\pageref{st:sgsiB-0}; App.~\ref{app:pf-ctl}
\par\noindent\hangindent=1em \isn{sgsiB\_def}, p.~\pageref{st:sgsiB-def}; \ref{prop:indrule}
\par\noindent\hangindent=1em \isn{sgsiB\_Suc}, p.~\pageref{st:sgsiB-Suc}; App.~\ref{app:pf-ctl}
\par\noindent\hangindent=1em \isn{rga.sgsq\_accRelN\_pk}, p.~\pageref{st:sgsq-accRelN-pk}; App.~\ref{app:four-top}
\par\noindent\hangindent=1em \isn{sri\_host0.sgst\_A0}, p.~\pageref{st:sgst-A0}; App.~\ref{app:pf-ctl}
\par\noindent\hangindent=1em \isn{rga.sgst\_ante\_def}, p.~\pageref{st:sgst-ante-def}; \S\ref{sec:tables}
\par\noindent\hangindent=1em \isn{rga.sgst\_body\_def}, p.~\pageref{st:sgst-body-def}; \S\ref{sec:tables}
\par\noindent\hangindent=1em \isn{rga.sgst\_consistent}, p.~\pageref{st:sgst-consistent}; \S\ref{sec:tables}
\par\noindent\hangindent=1em \isn{rga.sgst\_consistent\_gfix}, p.~\pageref{st:sgst-consistent-gfix}; \S\ref{sec:tables}
\par\noindent\hangindent=1em \isn{sri\_host0.sgst\_E0}, p.~\pageref{st:sgst-E0}; App.~\ref{app:pf-ctl}
\par\noindent\hangindent=1em \isn{rga.sgst\_F0\_bot}, p.~\pageref{st:sgst-F0-bot}; \S\ref{sec:tables}
\par\noindent\hangindent=1em \isn{rga.sgst\_F1}, p.~\pageref{st:sgst-F1}; \S\ref{sec:tables}
\par\noindent\hangindent=1em \isn{rga.sgst\_gd}, p.~\pageref{st:sgst-gd}; \S\ref{sec:tables}
\par\noindent\hangindent=1em \isn{sri\_host0.sgst\_I1}, p.~\pageref{st:sgst-I1}; App.~\ref{app:pf-ctl}
\par\noindent\hangindent=1em \isn{rga.sgst\_lt01}, p.~\pageref{st:sgst-lt01}; App.~\ref{app:pf-ctl}
\par\noindent\hangindent=1em \isn{rga.sgst\_not\_from\_F1\_gfix}, p.~\pageref{st:sgst-not-from-F1-gfix}; \S\ref{sec:tables}
\par\noindent\hangindent=1em \isn{rga.sgst\_not\_from\_F1\_noX}, p.~\pageref{st:sgst-not-from-F1-noX}; \S\ref{sec:tables}
\par\noindent\hangindent=1em \isn{rga.sgst\_sound}, p.~\pageref{st:sgst-sound}; \S\ref{sec:tables}
\par\noindent\hangindent=1em \isn{rga.sgst\_sound\_gfix}, p.~\pageref{st:sgst-sound-gfix}; \S\ref{sec:tables}
\par\noindent\hangindent=1em \isn{rga.sgst\_tab}, p.~\pageref{st:sgst-tab}; \S\ref{sec:tables}
\par\noindent\hangindent=1em \isn{rga.sgu\_consistent}, p.~\pageref{st:sgu-consistent}; \S\ref{sec:interp}
\par\noindent\hangindent=1em \isn{rga.sgu\_WF\_bh}, p.~\pageref{st:sgu-WF-bh}; App.~\ref{app:ct-top}
\par\noindent\hangindent=1em \isn{rga.sgu\_WF\_otk}, p.~\pageref{st:sgu-WF-otk}; \ref{thm:four}(2), \S\ref{sec:cmp-wfk}
\par\noindent\hangindent=1em \isn{sgf\_hostG.sgv\_acc\_intro}, p.~\pageref{st:sgv-acc-intro}; App.~\ref{app:kit-top}
\par\noindent\hangindent=1em \isn{sgv\_exG.sgv\_accbiv\_R}, p.~\pageref{st:sgv-accbiv-R}; App.~\ref{app:veb}
\par\noindent\hangindent=1em \isn{rga.sgv\_ante\_def}, p.~\pageref{st:sgv-ante-def}; \ref{thm:veblen}
\par\noindent\hangindent=1em \isn{sgf\_host.sgv\_e0\_pos}, p.~\pageref{st:sgv-e0-pos}; App.~\ref{app:s4-top}
\par\noindent\hangindent=1em \isn{sgf\_host.sgv\_e0\_step\_gi}, p.~\pageref{st:sgv-e0-step-gi}; App.~\ref{app:s4-top}
\par\noindent\hangindent=1em \isn{sgf\_host.sgv\_e0\_step\_rev}, p.~\pageref{st:sgv-e0-step-rev}; App.~\ref{app:s4-top}
\par\noindent\hangindent=1em \isn{rga.sgv\_empty\_iga}, p.~\pageref{st:sgv-empty-iga}; \ref{thm:empty}
\par\noindent\hangindent=1em \isn{rga.sgv\_empty\_step}, p.~\pageref{st:sgv-empty-step}; \ref{thm:empty}
\par\noindent\hangindent=1em \isn{sgf\_hostG.sgv\_g\_IH}, p.~\pageref{st:sgv-g-IH}; App.~\ref{app:kit-top}
\par\noindent\hangindent=1em \isn{sri\_host.sgv\_gcalc}, p.~\pageref{st:sgv-gcalc}; App.~\ref{app:s4-top}
\par\noindent\hangindent=1em \isn{sgf\_hostG.sgv\_gcalc\_gfix}, p.~\pageref{st:sgv-gcalc-gfix}; App.~\ref{app:s4-top}
\par\noindent\hangindent=1em \isn{gi.sgv\_gi\_not\_RCacc}, p.~\pageref{st:sgv-gi-not-RCacc}; App.~\ref{app:veb}
\par\noindent\hangindent=1em \isn{sgv\_exG.sgv\_giv\_incl}, p.~\pageref{st:sgv-giv-incl}; \ref{thm:veblen}
\par\noindent\hangindent=1em \isn{sgf\_hostG.sgv\_iga\_incl}, p.~\pageref{st:sgv-iga-incl}; App.~\ref{app:s4-top}
\par\noindent\hangindent=1em \isn{rga.sgv\_iga\_incl\_tab}, p.~\pageref{st:sgv-iga-incl-tab}; \ref{thm:empty}, \ref{rem:bound}
\par\noindent\hangindent=1em \isn{sgf\_hostG.sgv\_ir\_gfix\_par}, p.~\pageref{st:sgv-ir-gfix-par}; App.~\ref{app:s4-top}
\par\noindent\hangindent=1em \isn{sgf\_hostG.sgv\_Lgen}, p.~\pageref{st:sgv-Lgen}; \ref{thm:veblen}
\par\noindent\hangindent=1em \isn{sgv\_exG.sgv\_lgen\_hyp\_holds}, p.~\pageref{st:sgv-lgen-hyp-holds}; App.~\ref{app:veb}
\par\noindent\hangindent=1em \isn{sgf\_hostG.sgv\_LgenR}, p.~\pageref{st:sgv-LgenR}; App.~\ref{app:veb}
\par\noindent\hangindent=1em \isn{rga.sgv\_omv\_trmWF\_natD\_wf}, p.~\pageref{st:sgv-omv-trmWF-natD-wf}; App.~\ref{app:cmp-top}
\par\noindent\hangindent=1em \isn{rga.sgv\_posP\_iff}, p.~\pageref{st:sgv-posP-iff}; \S\ref{sec:gfix}
\par\noindent\hangindent=1em \isn{sgv\_exG.sgv\_RC\_of\_acc}, p.~\pageref{st:sgv-RC-of-acc}; App.~\ref{app:veb}
\par\noindent\hangindent=1em \isn{gcalc\_gfix.sgv\_RCacc\_of\_accbiv}, p.~\pageref{st:sgv-RCacc-of-accbiv}; App.~\ref{app:veb}
\par\noindent\hangindent=1em \isn{sgv\_exG.sgv\_RCall\_main}, p.~\pageref{st:sgv-RCall-main}; App.~\ref{app:veb}
\par\noindent\hangindent=1em \isn{rga.sgv\_separation}, p.~\pageref{st:sgv-separation}; \ref{thm:veblen}
\par\noindent\hangindent=1em \isn{rga.sgv\_T1\_WF}, p.~\pageref{st:sgv-T1-WF}; \ref{thm:veblen}
\par\noindent\hangindent=1em \isn{rga.sgv\_T1\_wf\_vOp}, p.~\pageref{st:sgv-T1-wf-vOp}; \S\ref{sec:cmp-how}
\par\noindent\hangindent=1em \isn{rga.sgv\_tables\_separation}, p.~\pageref{st:sgv-tables-separation}; \ref{thm:veblen}
\par\noindent\hangindent=1em \isn{sgf\_hostG.sgv\_TI}, p.~\pageref{st:sgv-TI}; App.~\ref{app:kit-top}
\par\noindent\hangindent=1em \isn{sgf\_hostG.sgv\_TI\_R}, p.~\pageref{st:sgv-TI-R}; App.~\ref{app:veb}
\par\noindent\hangindent=1em \isn{sgv\_exG.sgv\_WF\_gamma0}, p.~\pageref{st:sgv-WF-gamma0}; \ref{thm:veblen}
\par\noindent\hangindent=1em \isn{gcalc\_gfix.sgv\_WF\_gamma0\_of\_RCacc}, p.~\pageref{st:sgv-WF-gamma0-of-RCacc}; App.~\ref{app:veb}
\par\noindent\hangindent=1em \isn{kS.sgv\_wpI\_allW}, p.~\pageref{st:sgv-wpI-allW}; \S\ref{app:lvl-cnf}
\par\noindent\hangindent=1em \isn{rga.sig\_kc}, locale, assumption or constant; \S\ref{app:cmp-interp}
\par\noindent\hangindent=1em \isn{gcalc\_sig\_strip.sigma\_contrapos}, p.~\pageref{st:sigma-contrapos}; App.~\ref{app:tr-conIGA}
\par\noindent\hangindent=1em \isn{rga.sit\_ax\_eqs}, p.~\pageref{st:sit-ax-eqs}; \S\ref{app:cmp-interp}
\par\noindent\hangindent=1em \isn{rga.sit\_ax\_suc}, p.~\pageref{st:sit-ax-suc}; \S\ref{app:cmp-interp}
\par\noindent\hangindent=1em \isn{rga.sit\_body\_id}, p.~\pageref{st:sit-body-id}; \S\ref{app:cmp-interp}
\par\noindent\hangindent=1em \isn{rga.sit\_clo\_ax}, p.~\pageref{st:sit-clo-ax}; \S\ref{app:cmp-interp}
\par\noindent\hangindent=1em \isn{rga.sit\_clo\_rule}, p.~\pageref{st:sit-clo-rule}; \S\ref{app:cmp-interp}
\par\noindent\hangindent=1em \isn{sit\_CloAx}, locale, assumption or constant; \S\ref{app:cmp-interp}
\par\noindent\hangindent=1em \isn{rga.sit\_consistent}, p.~\pageref{st:sit-consistent}; \S\ref{sec:interp}
\par\noindent\hangindent=1em \isn{sit\_cut}, p.~\pageref{st:sit-cut}; \S\ref{app:cmp-interp}
\par\noindent\hangindent=1em \isn{rga.sit\_dar}, locale, assumption or constant; \S\ref{app:cmp-interp}
\par\noindent\hangindent=1em \isn{rga.sit\_dar\_rgd}, p.~\pageref{st:sit-dar-rgd}; \S\ref{app:cmp-interp}
\par\noindent\hangindent=1em \isn{sit\_derives}, locale, assumption or constant; \S\ref{sec:interp}
\par\noindent\hangindent=1em \isn{sit\_derives\_ok}, p.~\pageref{st:sit-derives-ok}; \S\ref{app:cmp-interp}
\par\noindent\hangindent=1em \isn{sit\_derives\_sub}, p.~\pageref{st:sit-derives-sub}; \S\ref{sec:interp}
\par\noindent\hangindent=1em \isn{rga.sit\_dq}, locale, assumption or constant; \S\ref{app:cmp-interp}
\par\noindent\hangindent=1em \isn{sit\_eq\_cong\_tm}, p.~\pageref{st:sit-eq-cong-tm}; \S\ref{app:cmp-interp}
\par\noindent\hangindent=1em \isn{sit\_eq\_congC}, p.~\pageref{st:sit-eq-congC}; \S\ref{app:cmp-interp}
\par\noindent\hangindent=1em \isn{sit\_eq\_congS}, p.~\pageref{st:sit-eq-congS}; \S\ref{app:cmp-interp}
\par\noindent\hangindent=1em \isn{sit\_eq\_replB}, p.~\pageref{st:sit-eq-replB}; \S\ref{app:cmp-interp}
\par\noindent\hangindent=1em \isn{sit\_eq\_sym}, p.~\pageref{st:sit-eq-sym}; \S\ref{app:cmp-interp}
\par\noindent\hangindent=1em \isn{sit\_eq\_trans}, p.~\pageref{st:sit-eq-trans}; \S\ref{app:cmp-interp}
\par\noindent\hangindent=1em \isn{sit\_fm}, locale, assumption or constant; \S\ref{app:cmp-interp}
\par\noindent\hangindent=1em \isn{sit\_fp\_inv}, p.~\pageref{st:sit-fp-inv}; \S\ref{sec:interp}
\par\noindent\hangindent=1em \isn{rga.sit\_ind\_ax}, p.~\pageref{st:sit-ind-ax}; \S\ref{sec:interp}
\par\noindent\hangindent=1em \isn{sit\_ind\_axiom}, p.~\pageref{st:sit-ind-axiom}; \S\ref{sec:interp}
\par\noindent\hangindent=1em \isn{rga.sit\_ind\_rule}, p.~\pageref{st:sit-ind-rule}; \S\ref{app:cmp-interp}
\par\noindent\hangindent=1em \isn{sit\_IndAx}, locale, assumption or constant; \S\ref{app:cmp-interp}
\par\noindent\hangindent=1em \isn{rga.sit\_interp}, p.~\pageref{st:sit-interp}; \S\ref{sec:interp}
\par\noindent\hangindent=1em \isn{rga.sit\_interp\_ar}, p.~\pageref{st:sit-interp-ar}; \S\ref{app:cmp-interp}
\par\noindent\hangindent=1em \isn{rga.sit\_interp\_dar}, p.~\pageref{st:sit-interp-dar}; \S\ref{sec:interp}
\par\noindent\hangindent=1em \isn{rga.sit\_interp\_gen}, p.~\pageref{st:sit-interp-gen}; \S\ref{app:cmp-interp}
\par\noindent\hangindent=1em \isn{rga.sit\_Phi}, locale, assumption or constant; \S\ref{app:cmp-interp}
\par\noindent\hangindent=1em \isn{rga.sit\_Phi\_pos}, p.~\pageref{st:sit-Phi-pos}; \S\ref{app:cmp-interp}
\par\noindent\hangindent=1em \isn{sit\_prS}, locale, assumption or constant; \S\ref{app:cmp-interp}
\par\noindent\hangindent=1em \isn{sit\_prS\_all}, p.~\pageref{st:sit-prS-all}; \S\ref{sec:interp}
\par\noindent\hangindent=1em \isn{rga.sit\_prS\_host}, p.~\pageref{st:sit-prS-host}; \S\ref{sec:interp}
\par\noindent\hangindent=1em \isn{sit\_rename}, p.~\pageref{st:sit-rename}; \S\ref{app:cmp-interp}
\par\noindent\hangindent=1em \isn{rga.sit\_rgd}, locale, assumption or constant; \S\ref{app:cmp-interp}
\par\noindent\hangindent=1em \isn{rga.sit\_rgd\_B}, p.~\pageref{st:sit-rgd-B}; \S\ref{app:cmp-interp}
\par\noindent\hangindent=1em \isn{rga.sit\_rgd\_iff}, p.~\pageref{st:sit-rgd-iff}; \S\ref{sec:interp}
\par\noindent\hangindent=1em \isn{sit\_S2}, locale, assumption or constant; \S\ref{app:cmp-interp}
\par\noindent\hangindent=1em \isn{rga.sit\_S2\_clo\_host}, p.~\pageref{st:sit-S2-clo-host}; \S\ref{sec:interp}
\par\noindent\hangindent=1em \isn{rga.sit\_S2\_ind\_host}, p.~\pageref{st:sit-S2-ind-host}; \S\ref{sec:interp}
\par\noindent\hangindent=1em \isn{rga.sit\_S2\_inv\_host}, p.~\pageref{st:sit-S2-inv-host}; \S\ref{sec:interp}
\par\noindent\hangindent=1em \isn{sit\_S2\_ok}, p.~\pageref{st:sit-S2-ok}; \S\ref{sec:interp}
\par\noindent\hangindent=1em \isn{sit\_spec\_ok}, locale, assumption or constant; \S\ref{sec:interp}
\par\noindent\hangindent=1em \isn{rga.sit\_step}, p.~\pageref{st:sit-step}; \S\ref{app:cmp-interp}
\par\noindent\hangindent=1em \isn{sit\_subst1}, p.~\pageref{st:sit-subst1}; \S\ref{app:cmp-interp}
\par\noindent\hangindent=1em \isn{sit\_tm}, locale, assumption or constant; \S\ref{app:cmp-interp}
\par\noindent\hangindent=1em \isn{rga.sit\_tr}, locale, assumption or constant; \S\ref{app:cmp-interp}
\par\noindent\hangindent=1em \isn{rga.sit\_tr\_impE}, p.~\pageref{st:sit-tr-impE}; \S\ref{app:cmp-interp}
\par\noindent\hangindent=1em \isn{rga.sit\_tr\_impI}, p.~\pageref{st:sit-tr-impI}; \S\ref{app:cmp-interp}
\par\noindent\hangindent=1em \isn{rga.sit\_tr\_s0}, p.~\pageref{st:sit-tr-s0}; \S\ref{app:cmp-interp}
\par\noindent\hangindent=1em \isn{rga.sit\_tr\_sg}, p.~\pageref{st:sit-tr-sg}; \S\ref{app:cmp-interp}
\par\noindent\hangindent=1em \isn{rga.sit\_tr\_subst}, p.~\pageref{st:sit-tr-subst}; \S\ref{app:cmp-interp}
\par\noindent\hangindent=1em \isn{rga.sit\_trt}, locale, assumption or constant; \S\ref{app:cmp-interp}
\par\noindent\hangindent=1em \isn{rga.sit\_unfold}, p.~\pageref{st:sit-unfold}; \S\ref{app:cmp-interp}
\par\noindent\hangindent=1em \isn{rga.sit\_W}, locale, assumption or constant; \S\ref{app:cmp-interp}
\par\noindent\hangindent=1em \isn{rga.sit\_W\_eq}, p.~\pageref{st:sit-W-eq}; \S\ref{app:cmp-interp}
\par\noindent\hangindent=1em \isn{rga.sit\_W\_ok}, p.~\pageref{st:sit-W-ok}; \S\ref{app:cmp-interp}
\par\noindent\hangindent=1em \isn{sit\_weakD}, p.~\pageref{st:sit-weakD}; \S\ref{app:cmp-interp}
\par\noindent\hangindent=1em \isn{sit\_weakG}, p.~\pageref{st:sit-weakG}; \S\ref{app:cmp-interp}
\par\noindent\hangindent=1em \isn{sit\_wf}, locale, assumption or constant; \S\ref{app:cmp-interp}
\par\noindent\hangindent=1em \isn{sit\_zero\_or\_suc}, p.~\pageref{st:sit-zero-or-suc}; \S\ref{app:cmp-interp}
\par\noindent\hangindent=1em \isn{rga.sit\_ZS\_host}, p.~\pageref{st:sit-ZS-host}; \S\ref{app:cmp-interp}
\par\noindent\hangindent=1em \isn{sri\_hostv.sri\_acc\_conj}, p.~\pageref{st:sri-acc-conj}; \ref{lem:lvldown}
\par\noindent\hangindent=1em \isn{rga.sri\_acc\_def}, p.~\pageref{st:sri-acc-def}; \ref{def:package}
\par\noindent\hangindent=1em \isn{rga.sri\_accPhi\_def}, p.~\pageref{st:sri-accPhi-def}; \ref{def:package}
\par\noindent\hangindent=1em \isn{sri\_sound.sri\_base\_omega\_true}, p.~\pageref{st:sri-base-omega-true}; App.~\ref{app:cmp-top}
\par\noindent\hangindent=1em \isn{rga.sri\_cnf\_lt\_def}, p.~\pageref{st:sri-cnf-lt-def}; \S\ref{sec:lanecnf}
\par\noindent\hangindent=1em \isn{rga.sri\_cnf\_lt\_irrefl}, p.~\pageref{st:sri-cnf-lt-irrefl}; \S\ref{sec:lanecnf}
\par\noindent\hangindent=1em \isn{rga.sri\_cnf\_lt\_zero}, p.~\pageref{st:sri-cnf-lt-zero}; \S\ref{sec:lanecnf}
\par\noindent\hangindent=1em \isn{rga.sri\_cnf\_ordv}, p.~\pageref{st:sri-cnf-ordv}; \S\ref{sec:lanecnf}
\par\noindent\hangindent=1em \isn{rga.sri\_cnfP\_def}, p.~\pageref{st:sri-cnfP-def}; \S\ref{sec:lanecnf}, \S\ref{app:lvl-cnf}
\par\noindent\hangindent=1em \isn{rga.sri\_cnfR\_def}, p.~\pageref{st:sri-cnfR-def}; \S\ref{sec:lanecnf}
\par\noindent\hangindent=1em \isn{sri\_host0.sri\_complete\_open}, p.~\pageref{st:sri-complete-open+1}; \ref{thm:complete}
\par\noindent\hangindent=1em \isn{sri\_sound.sri\_consistent}, p.~\pageref{st:sri-consistent}; App.~\ref{app:pf-sound}
\par\noindent\hangindent=1em \isn{sri\_host.sri\_derives}, locale, assumption or constant; \ref{def:host}
\par\noindent\hangindent=1em \isn{sri\_host.sri\_derives\_def}, p.~\pageref{st:sri-derives-def}; \ref{def:host}
\par\noindent\hangindent=1em \isn{sri\_host.sri\_derivesB\_sub}, p.~\pageref{st:sri-derivesB-sub}; App.~\ref{app:lvl-top}
\par\noindent\hangindent=1em \isn{sri\_hostv0.sri\_E\_sound}, p.~\pageref{st:sri-E-sound}; \ref{thm:sound}
\par\noindent\hangindent=1em \isn{sri\_hostv0.sri\_E\_step}, p.~\pageref{st:sri-E-step}; \ref{thm:sound}
\par\noindent\hangindent=1em \isn{sri\_tab.sri\_EI}, p.~\pageref{st:sri-EI}; \S\ref{sec:rows}
\par\noindent\hangindent=1em \isn{sri\_host.sri\_empty\_derives}, p.~\pageref{st:sri-empty-derives}; App.~\ref{app:s4-top}
\par\noindent\hangindent=1em \isn{sri\_sound.sri\_ent\_sound\_at}, p.~\pageref{st:sri-ent-sound-at}; \ref{rem:bound}
\par\noindent\hangindent=1em \isn{sri\_host.sri\_entails\_sub0}, p.~\pageref{st:sri-entails-sub0}; \ref{rem:bound}
\par\noindent\hangindent=1em \isn{rga.sri\_ext\_entails}, p.~\pageref{st:sri-ext-entails}; App.~\ref{app:ct-top}
\par\noindent\hangindent=1em \isn{rga.sri\_ext\_mor}, p.~\pageref{st:sri-ext-mor}; App.~\ref{app:ct-top}
\par\noindent\hangindent=1em \isn{sri\_tab.sri\_F\_def}, p.~\pageref{st:sri-F-def}; \S\ref{sec:rows}
\par\noindent\hangindent=1em \isn{sri\_gd}, locale, assumption or constant; \ref{def:gd}
\par\noindent\hangindent=1em \isn{sri\_hostv.sri\_gd\_down}, p.~\pageref{st:sri-gd-down}; \ref{lem:lvldown}
\par\noindent\hangindent=1em \isn{rga.sri\_gd\_ok}, p.~\pageref{st:sri-gd-ok}; App.~\ref{app:pf-sound}
\par\noindent\hangindent=1em \isn{rga.sri\_gt\_inst}, p.~\pageref{st:sri-gt-inst}; App.~\ref{app:ct-top}
\par\noindent\hangindent=1em \isn{rga.sri\_host\_empty}, p.~\pageref{st:sri-host-empty}; App.~\ref{app:s4-top}
\par\noindent\hangindent=1em \isn{rga.sri\_host\_scanI}, p.~\pageref{st:sri-host-scanI}; App.~\ref{app:pf-sound}
\par\noindent\hangindent=1em \isn{sri\_tab.sri\_I\_IB}, p.~\pageref{st:sri-I-IB}; \S\ref{sec:rows}
\par\noindent\hangindent=1em \isn{sri\_host0.sri\_I\_sound}, p.~\pageref{st:sri-I-sound}; \ref{thm:sound}
\par\noindent\hangindent=1em \isn{sri\_tab.sri\_IBI}, p.~\pageref{st:sri-IBI}; \S\ref{sec:rows}, \ref{rem:bound}
\par\noindent\hangindent=1em \isn{sri\_host.sri\_ir\_E}, p.~\pageref{st:sri-ir-E}; App.~\ref{app:pf-ctl}, \S\ref{app:lvl-cnf}
\par\noindent\hangindent=1em \isn{sri\_host0.sri\_ir\_I}, p.~\pageref{st:sri-ir-I}; App.~\ref{app:pf-sound}
\par\noindent\hangindent=1em \isn{sri\_host.sri\_L\_def}, p.~\pageref{st:sri-L-def}; \S\ref{sec:eval}
\par\noindent\hangindent=1em \isn{sri\_lev}, locale, assumption or constant; \S\ref{sec:eval}
\par\noindent\hangindent=1em \isn{sri\_hostv.sri\_level\_down}, p.~\pageref{st:sri-level-down}; \ref{lem:lvldown}
\par\noindent\hangindent=1em \isn{sri\_lex}, locale, assumption or constant; \S\ref{sec:eval}
\par\noindent\hangindent=1em \isn{rga.sri\_ltR\_def}, p.~\pageref{st:sri-ltR-def}; \ref{def:package}
\par\noindent\hangindent=1em \isn{rga.sri\_ltT\_def}, p.~\pageref{st:sri-ltT-def}; \ref{def:package}
\par\noindent\hangindent=1em \isn{sri\_hostv.sri\_lvl\_down}, p.~\pageref{st:sri-lvl-down}; \ref{lem:lvldown}, \ref{rem:bound}
\par\noindent\hangindent=1em \isn{sri\_host.sri\_lvl\_up}, p.~\pageref{st:sri-lvl-up}; \ref{lem:lvldown}
\par\noindent\hangindent=1em \isn{sri\_mor.sri\_mor\_entails}, p.~\pageref{st:sri-mor-entails}; App.~\ref{app:ct-top}
\par\noindent\hangindent=1em \isn{sri\_sound.sri\_no\_contra}, p.~\pageref{st:sri-no-contra}; App.~\ref{app:s4-top}
\par\noindent\hangindent=1em \isn{sri\_ok}, p.~\pageref{st:sri-ok}; \ref{def:gd}
\par\noindent\hangindent=1em \isn{sri\_ord}, locale, assumption or constant; \ref{def:package}
\par\noindent\hangindent=1em \isn{rga.sri\_ord\_num}, p.~\pageref{st:sri-ord-num}; App.~\ref{app:pf-ctl}
\par\noindent\hangindent=1em \isn{sri\_ordv}, locale, assumption or constant; \ref{def:package}
\par\noindent\hangindent=1em \isn{sri\_ordv\_axioms\_def}, p.~\pageref{st:sri-ordv-axioms-def}; \ref{def:package}
\par\noindent\hangindent=1em \isn{rga.sri\_ordv\_num}, p.~\pageref{st:sri-ordv-num}; \ref{def:package}, \ref{thm:controls}
\par\noindent\hangindent=1em \isn{sri\_host.sri\_owsjt\_def}, p.~\pageref{st:sri-owsjt-def}; \S\ref{sec:eval}
\par\noindent\hangindent=1em \isn{sri\_sound.sri\_prf\_sound}, p.~\pageref{st:sri-prf-sound}; \ref{thm:sound}
\par\noindent\hangindent=1em \isn{sri\_sound.sri\_provable\_true}, p.~\pageref{st:sri-provable-true}; App.~\ref{app:pf-sound}
\par\noindent\hangindent=1em \isn{sri\_sound.sri\_ri\_not\_refuted}, p.~\pageref{st:sri-ri-not-refuted}; \S\ref{sec:offers}
\par\noindent\hangindent=1em \isn{sri\_sound\_axioms\_def}, p.~\pageref{st:sri-sound-axioms-def}; \ref{thm:sound}
\par\noindent\hangindent=1em \isn{sri\_hostv0.sri\_sound\_iff\_truths}, p.~\pageref{st:sri-sound-iff-truths}; \ref{thm:complete}
\par\noindent\hangindent=1em \isn{rga.sri\_sound\_noX}, p.~\pageref{st:sri-sound-noX}; App.~\ref{app:pf-sound}
\par\noindent\hangindent=1em \isn{sri\_host.sri\_T\_def}, p.~\pageref{st:sri-T-def}; \S\ref{sec:eval}
\par\noindent\hangindent=1em \isn{sri\_tab}, locale, assumption or constant; \ref{def:table}
\par\noindent\hangindent=1em \isn{sri\_tab\_axioms\_def}, p.~\pageref{st:sri-tab-axioms-def}; \ref{def:table}
\par\noindent\hangindent=1em \isn{rga.sri\_tab\_lvI}, p.~\pageref{st:sri-tab-lvI}; App.~\ref{app:s4-top}
\par\noindent\hangindent=1em \isn{rga.sri\_tab\_numI}, p.~\pageref{st:sri-tab-numI}; App.~\ref{app:pf-ctl}
\par\noindent\hangindent=1em \isn{sri\_tab\_re}, locale, assumption or constant; \ref{def:pg}
\par\noindent\hangindent=1em \isn{sri\_tab\_re\_axioms\_def}, p.~\pageref{st:sri-tab-re-axioms-def}; \ref{def:pg}
\par\noindent\hangindent=1em \isn{rga.sri\_tab\_re\_fin}, p.~\pageref{st:sri-tab-re-fin}; \S\ref{sec:intro}, \ref{def:pg}
\par\noindent\hangindent=1em \isn{rga.sri\_tab\_scanI}, p.~\pageref{st:sri-tab-scanI}; \ref{prop:scan}
\par\noindent\hangindent=1em \isn{sri\_host.sri\_wstrue\_def}, p.~\pageref{st:sri-wstrue-def}; \S\ref{sec:eval}
\par\noindent\hangindent=1em \isn{rga.stu\_acc\_scan}, p.~\pageref{st:stu-acc-scan}; App.~\ref{app:fam-family}
\par\noindent\hangindent=1em \isn{rga.stu\_consistent}, p.~\pageref{st:stu-consistent}; \S\ref{sec:family}
\par\noindent\hangindent=1em \isn{rga.stu\_E\_Union}, p.~\pageref{st:stu-E-Union}; \S\ref{sec:family}
\par\noindent\hangindent=1em \isn{rga.stu\_incl}, p.~\pageref{st:stu-incl}; \S\ref{sec:family}
\par\noindent\hangindent=1em \isn{rga.stu\_incl\_entails}, p.~\pageref{st:stu-incl-entails}; \S\ref{sec:family}
\par\noindent\hangindent=1em \isn{rga.stu\_incl\_tab}, p.~\pageref{st:stu-incl-tab}; App.~\ref{app:fam-family}
\par\noindent\hangindent=1em \isn{rga.stu\_pair}, p.~\pageref{st:stu-pair}; \S\ref{sec:family}
\par\noindent\hangindent=1em \isn{rga.stu\_sound}, p.~\pageref{st:stu-sound}; \S\ref{sec:family}
\par\noindent\hangindent=1em \isn{rga.stu\_step}, p.~\pageref{st:stu-step}; \S\ref{sec:family}
\par\noindent\hangindent=1em \isn{rga.stu\_tab}, p.~\pageref{st:stu-tab}; \S\ref{sec:family}
\par\noindent\hangindent=1em \isn{rga.stu\_tab\_lv}, p.~\pageref{st:stu-tab-lv}; \S\ref{sec:family}
\par\noindent\hangindent=1em \isn{rga.stuE\_def}, p.~\pageref{st:stuE-def}; \S\ref{sec:family}
\par\noindent\hangindent=1em \isn{rga.stw\_ConL\_faithful}, p.~\pageref{st:stw-ConL-faithful}; App.~\ref{app:fam-family}
\par\noindent\hangindent=1em \isn{rga.stw\_consistent}, p.~\pageref{st:stw-consistent}; \ref{thm:family}
\par\noindent\hangindent=1em \isn{rga.stw\_consistent\_via\_ConL}, p.~\pageref{st:stw-consistent-via-ConL}; App.~\ref{app:fam-family}
\par\noindent\hangindent=1em \isn{rga.stw\_dist}, p.~\pageref{st:stw-dist}; App.~\ref{app:fam-family}
\par\noindent\hangindent=1em \isn{rga.stw\_faithful}, p.~\pageref{st:stw-faithful}; \ref{thm:family}
\par\noindent\hangindent=1em \isn{rga.stw\_fk0}, p.~\pageref{st:stw-fk0}; App.~\ref{app:fam-family}
\par\noindent\hangindent=1em \isn{rga.stw\_fkU}, p.~\pageref{st:stw-fkU}; App.~\ref{app:fam-family}
\par\noindent\hangindent=1em \isn{rga.stw\_goedel2}, p.~\pageref{st:stw-goedel2}; \ref{thm:family}
\par\noindent\hangindent=1em \isn{rga.stw\_host}, p.~\pageref{st:stw-host}; App.~\ref{app:fam-family}
\par\noindent\hangindent=1em \isn{rga.stw\_host\_0\_eq}, p.~\pageref{st:stw-host-0-eq}; App.~\ref{app:fam-family}
\par\noindent\hangindent=1em \isn{rga.stw\_incl}, p.~\pageref{st:stw-incl}; \ref{thm:family}
\par\noindent\hangindent=1em \isn{rga.stw\_incl\_entails}, p.~\pageref{st:stw-incl-entails}; \ref{thm:family}
\par\noindent\hangindent=1em \isn{rga.stw\_incl\_le}, p.~\pageref{st:stw-incl-le}; \ref{thm:family}
\par\noindent\hangindent=1em \isn{rga.stw\_incl\_tab}, p.~\pageref{st:stw-incl-tab}; App.~\ref{app:fam-family}
\par\noindent\hangindent=1em \isn{rga.stw\_pair}, p.~\pageref{st:stw-pair}; \ref{thm:family}
\par\noindent\hangindent=1em \isn{rga.stw\_S\_k}, p.~\pageref{st:stw-S-k}; App.~\ref{app:fam-family}
\par\noindent\hangindent=1em \isn{rga.stw\_step}, p.~\pageref{st:stw-step}; \ref{thm:family}
\par\noindent\hangindent=1em \isn{rga.stw\_T\_0}, p.~\pageref{st:stw-T-0}; \ref{thm:family}
\par\noindent\hangindent=1em \isn{rga.stw\_T\_ok}, p.~\pageref{st:stw-T-ok}; App.~\ref{app:fam-family}
\par\noindent\hangindent=1em \isn{rga.stw\_T\_wftx}, p.~\pageref{st:stw-T-wftx}; App.~\ref{app:fam-family}
\par\noindent\hangindent=1em \isn{rga.stw\_tab\_lv}, p.~\pageref{st:stw-tab-lv}; App.~\ref{app:fam-family}
\par\noindent\hangindent=1em \isn{rga.stw\_tab\_re}, p.~\pageref{st:stw-tab-re}; App.~\ref{app:fam-family}
\par\noindent\hangindent=1em \isn{rga.stw\_trcC\_top}, p.~\pageref{st:stw-trcC-top}; App.~\ref{app:fam-family}
\par\noindent\hangindent=1em \isn{rga.stw\_trcCG\_top}, p.~\pageref{st:stw-trcCG-top}; App.~\ref{app:fam-family}
\par\noindent\hangindent=1em \isn{rga.stwAnte\_def}, p.~\pageref{st:stwAnte-def}; \ref{thm:family}
\par\noindent\hangindent=1em \isn{rga.stwAr\_def}, p.~\pageref{st:stwAr-def}; \ref{thm:family}
\par\noindent\hangindent=1em \isn{rga.stwE\_def}, p.~\pageref{st:stwE-def}; \ref{thm:family}
\par\noindent\hangindent=1em \isn{rga.stwLv\_def}, p.~\pageref{st:stwLv-def}; \ref{thm:family}
\par\noindent\hangindent=1em \isn{stwS}, p.~\pageref{st:stwS}; \ref{thm:family}
\par\noindent\hangindent=1em \isn{rga.stwT\_def}, p.~\pageref{st:stwT-def}; \ref{thm:family}
\par\noindent\hangindent=1em \isn{rga.tblShift\_hostLg}, p.~\pageref{st:tblShift-hostLg}; App.~\ref{app:tr-conIGA}
\par\noindent\hangindent=1em \isn{rga.tc0\_B\_def}, p.~\pageref{st:tc0-B-def}; \ref{prop:classmem}
\par\noindent\hangindent=1em \isn{rga.tc0\_bot\_def}, p.~\pageref{st:tc0-bot-def}; \ref{prop:classset}
\par\noindent\hangindent=1em \isn{rga.tc0\_cS\_def}, p.~\pageref{st:tc0-cS-def}; \ref{prop:classmem}
\par\noindent\hangindent=1em \isn{rga.tc0\_cS\_pt}, p.~\pageref{st:tc0-cS-pt}; \S\ref{app:lvl-cnf}
\par\noindent\hangindent=1em \isn{c3x\_tr.tc0\_found}, p.~\pageref{st:tc0-found}; \ref{prop:classset}
\par\noindent\hangindent=1em \isn{rga.tc0\_M\_def}, p.~\pageref{st:tc0-M-def}; \ref{prop:classmem}
\par\noindent\hangindent=1em \isn{rga.tc0\_Phi0\_def}, p.~\pageref{st:tc0-Phi0-def}; \ref{prop:classmem}
\par\noindent\hangindent=1em \isn{rga.tc0\_Set\_def}, p.~\pageref{st:tc0-Set-def}; \ref{prop:classmem}
\par\noindent\hangindent=1em \isn{c3x\_tr.tc0\_Set\_intro}, p.~\pageref{st:tc0-Set-intro}; \S\ref{app:lvl-cnf}
\par\noindent\hangindent=1em \isn{c3x\_tr.tc0\_Set\_tag}, p.~\pageref{st:tc0-Set-tag}; \S\ref{app:lvl-cnf}
\par\noindent\hangindent=1em \isn{rga.tc0\_tc\_def}, p.~\pageref{st:tc0-tc-def}; \ref{prop:classmem}
\par\noindent\hangindent=1em \isn{c3x\_trc.tc0\_tin\_cxc}, p.~\pageref{st:tc0-tin-cxc}; \ref{prop:classmem}
\par\noindent\hangindent=1em \isn{rga.tc0\_tout\_set}, p.~\pageref{st:tc0-tout-set}; \S\ref{app:lvl-cnf}
\par\noindent\hangindent=1em \isn{lvg.tc0\_tout\_setg}, p.~\pageref{st:tc0-tout-setg}; \ref{prop:classset}
\par\noindent\hangindent=1em \isn{rga.tc0\_V\_found}, p.~\pageref{st:tc0-V-found}; \ref{prop:classset}
\par\noindent\hangindent=1em \isn{lvg.tc0\_V\_foundg}, p.~\pageref{st:tc0-V-foundg}; \ref{prop:classset}
\par\noindent\hangindent=1em \isn{rga.tc0\_V\_lane}, p.~\pageref{st:tc0-V-lane}; \ref{prop:classset}
\par\noindent\hangindent=1em \isn{lvg.tc0\_V\_laneg}, p.~\pageref{st:tc0-V-laneg}; \ref{prop:classset}
\par\noindent\hangindent=1em \isn{rga.tc0\_V\_mem\_set}, p.~\pageref{st:tc0-V-mem-set}; \S\ref{app:lvl-cnf}
\par\noindent\hangindent=1em \isn{lvg.tc0\_V\_mem\_setg}, p.~\pageref{st:tc0-V-mem-setg}; \S\ref{app:lvl-cnf}
\par\noindent\hangindent=1em \isn{rga.tc0\_W\_def}, p.~\pageref{st:tc0-W-def}; \ref{prop:classmem}
\par\noindent\hangindent=1em \isn{c3x\_trcG.tc0\_walk\_out}, p.~\pageref{st:tc0-walk-out}; \S\ref{app:lvl-cnf}
\par\noindent\hangindent=1em \isn{rga.tc0\_y2\_def}, p.~\pageref{st:tc0-y2-def}; \ref{prop:classset}
\par\noindent\hangindent=1em \isn{lvg.tcm\_lvwMg}, p.~\pageref{st:tcm-lvwMg}; \S\ref{app:lvl-cnf}
\par\noindent\hangindent=1em \isn{lvg.tcm\_mem}, p.~\pageref{st:tcm-mem}; \ref{prop:classmem}
\par\noindent\hangindent=1em \isn{rga.tcm\_mem\_cnf}, p.~\pageref{st:tcm-mem-cnf}; \ref{prop:classmem}
\par\noindent\hangindent=1em \isn{rga.tcm\_mem\_fin\_om}, p.~\pageref{st:tcm-mem-fin-om}; \ref{prop:classmem}
\par\noindent\hangindent=1em \isn{rga.tcm\_mem\_num}, p.~\pageref{st:tcm-mem-num}; \ref{prop:classmem}
\par\noindent\hangindent=1em \isn{rga.tcm\_mem\_om}, p.~\pageref{st:tcm-mem-om}; \ref{prop:classmem}
\par\noindent\hangindent=1em \isn{rga.tcm\_mem\_om\_om1}, p.~\pageref{st:tcm-mem-om-om1}; \ref{prop:classmem}
\par\noindent\hangindent=1em \isn{lvg0.tcs\_cS\_eq}, p.~\pageref{st:tcs-cS-eq}; \S\ref{app:lvl-cnf}
\par\noindent\hangindent=1em \isn{lvg0.tcs\_cS\_pt}, p.~\pageref{st:tcs-cS-pt}; \S\ref{app:lvl-cnf}
\par\noindent\hangindent=1em \isn{lvg.tcs\_down}, p.~\pageref{st:tcs-down}; \ref{prop:classset}
\par\noindent\hangindent=1em \isn{rga.tcs\_down\_cnf}, p.~\pageref{st:tcs-down-cnf}; \ref{prop:classset}
\par\noindent\hangindent=1em \isn{rga.tcs\_down\_fin\_om}, p.~\pageref{st:tcs-down-fin-om}; \ref{prop:classset}
\par\noindent\hangindent=1em \isn{rga.tcs\_down\_num}, p.~\pageref{st:tcs-down-num}; \ref{prop:classset}
\par\noindent\hangindent=1em \isn{rga.tcs\_down\_om\_om1}, p.~\pageref{st:tcs-down-om-om1}; \ref{prop:classset}
\par\noindent\hangindent=1em \isn{rga.tcs\_found\_om}, p.~\pageref{st:tcs-found-om}; \ref{prop:classset}
\par\noindent\hangindent=1em \isn{lvg.tcs\_mem\_all}, p.~\pageref{st:tcs-mem-all}; \ref{prop:classall}
\par\noindent\hangindent=1em \isn{rga.tcs\_mem\_all\_om}, p.~\pageref{st:tcs-mem-all-om}; \ref{prop:classall}
\par\noindent\hangindent=1em \isn{rga.tcs\_mem\_all\_omV}, p.~\pageref{st:tcs-mem-all-omV}; \ref{prop:classall}
\par\noindent\hangindent=1em \isn{lvg.tcs\_mem\_allG}, p.~\pageref{st:tcs-mem-allG}; \ref{prop:classall}
\par\noindent\hangindent=1em \isn{rga.tcs\_noncode\_lt\_om}, p.~\pageref{st:tcs-noncode-lt-om}; \ref{prop:classall}
\par\noindent\hangindent=1em \isn{lvg.tcs\_self\_bot}, p.~\pageref{st:tcs-self-bot}; \ref{prop:classset}
\par\noindent\hangindent=1em \isn{lvg.tcs\_set\_all}, p.~\pageref{st:tcs-set-all}; \ref{prop:classset}
\par\noindent\hangindent=1em \isn{rga.tcs\_set\_all\_cnf}, p.~\pageref{st:tcs-set-all-cnf}; \ref{prop:classset}
\par\noindent\hangindent=1em \isn{rga.tcs\_set\_cnf}, p.~\pageref{st:tcs-set-cnf}; \ref{prop:classset}
\par\noindent\hangindent=1em \isn{rga.tcs\_set\_om}, p.~\pageref{st:tcs-set-om}; \ref{prop:classset}
\par\noindent\hangindent=1em \isn{rga.tcs\_set\_om1}, p.~\pageref{st:tcs-set-om1}; \ref{prop:classset}
\par\noindent\hangindent=1em \isn{lvg0.tcs\_synR}, p.~\pageref{st:tcs-synR}; \S\ref{app:lvl-cnf}
\par\noindent\hangindent=1em \isn{rga.tcs\_y2\_not\_set\_cnf}, p.~\pageref{st:tcs-y2-not-set-cnf}; \ref{prop:classset}
\par\noindent\hangindent=1em \isn{rga.tcs\_y2\_underiv}, p.~\pageref{st:tcs-y2-underiv}; \ref{prop:classset}
\par\noindent\hangindent=1em \isn{rga.trmNatD\_def}, p.~\pageref{st:trmNatD-def}; \ref{thm:veblen}
\par\noindent\hangindent=1em \isn{rga.trmTr\_def}, p.~\pageref{st:trmTr-def}; \ref{thm:conIGA}
\par\noindent\hangindent=1em \isn{rga.trmWF\_def}, p.~\pageref{st:trmWF-def}; \ref{thm:veblen}
\par\noindent\hangindent=1em \isn{itb.up\_itb\_not\_omega\_sound}, p.~\pageref{st:up-itb-not-omega-sound}; \S\ref{sec:intro}
\par\noindent\hangindent=1em \isn{rga.vAcc\_def}, p.~\pageref{st:vAcc-def}; \ref{thm:veblen}
\par\noindent\hangindent=1em \isn{rga.veb\_denote}, p.~\pageref{st:veb-denote}; \S\ref{sec:cmp-wfv}
\par\noindent\hangindent=1em \isn{gcalc\_gfix.vk\_RCall\_main}, p.~\pageref{st:vk-RCall-main}; App.~\ref{app:veb}
\par\noindent\hangindent=1em \isn{vpc\_lt}, p.~\pageref{st:vpc-lt}; \S\ref{sec:cmp-wfv}
\par\noindent\hangindent=1em \isn{vpc\_lt\_tr}, p.~\pageref{st:vpc-lt-tr}; \S\ref{sec:cmp-wfv}
\par\noindent\hangindent=1em \isn{vpc\_mk}, p.~\pageref{st:vpc-mk}; \S\ref{sec:cmp-wfv}
\par\noindent\hangindent=1em \isn{vpc\_nf}, p.~\pageref{st:vpc-nf}; \S\ref{sec:cmp-wfv}
\par\noindent\hangindent=1em \isn{vpc\_phi\_cmp}, p.~\pageref{st:vpc-phi-cmp}; \S\ref{sec:cmp-wfv}
\par\noindent\hangindent=1em \isn{vpc\_probe}, p.~\pageref{st:vpc-probe}; \S\ref{sec:cmp-wfv}
\par\noindent\hangindent=1em \isn{vpc\_sum}, p.~\pageref{st:vpc-sum}; \S\ref{sec:cmp-wfv}
\par\noindent\hangindent=1em \isn{vpc\_tr\_bij}, p.~\pageref{st:vpc-tr-bij}; \S\ref{sec:cmp-wfv}
\par\noindent\hangindent=1em \isn{vpc\_tr\_def}, p.~\pageref{st:vpc-tr-def}; \S\ref{sec:cmp-wfv}
\par\noindent\hangindent=1em \isn{vpc\_valid\_iff\_nf}, p.~\pageref{st:vpc-valid-iff-nf}; \S\ref{sec:cmp-wfv}
\end{multicols}}

\end{document}